\documentclass[10pt,a4paper]{amsart}
\usepackage[T1]{fontenc}
\usepackage{lmodern,amsmath,amssymb,amsthm,mathtools}
\numberwithin{equation}{section}
\usepackage[left=24mm,right=24mm,top=24mm,bottom=25mm,headheight=13pt]{geometry}
\PassOptionsToPackage{expansion=false}{microtype}
\usepackage{graphicx,microtype,needspace,array}
\usepackage{xcolor}
\usepackage[bookmarksdepth=2,colorlinks=true,linkcolor=blue!45!black,citecolor=blue!45!black,urlcolor=blue!45!black]{hyperref}
\makeatletter
\renewcommand*\l@section{\@tocline{1}{2.25pt plus .5pt}{0pt}{}{\bfseries}}
\renewcommand*\l@subsection{\@tocline{2}{0pt}{1.7em}{2.8em}{}}
\makeatother
\newtheorem{theorem}{Theorem}[section]
\newtheorem{proposition}[theorem]{Proposition}
\newtheorem{lemma}[theorem]{Lemma}
\newtheorem{corollary}[theorem]{Corollary}
\theoremstyle{definition}
\newtheorem{definition}[theorem]{Definition}
\theoremstyle{remark}
\newtheorem{remark}[theorem]{Remark}
\newcommand{\C}{\mathbb C}
\newcommand{\Z}{\mathbb Z}
\newcommand{\OO}{\mathcal O}
\newcommand{\pp}{\mathfrak p}
\newcommand{\GL}{\operatorname{GL}}
\newcommand{\SL}{\operatorname{SL}}
\newcommand{\Tr}{\operatorname{Tr}}
\newcommand{\Nm}{\operatorname{Nm}}
\newcommand{\Sw}{\operatorname{Sw}}
\newcommand{\Ind}{\operatorname{Ind}}
\newcommand{\cInd}{\operatorname{c-Ind}}
\newcommand{\rec}{\operatorname{rec}}
\newcommand{\unr}{\operatorname{unr}}
\newcommand{\id}{\operatorname{id}}
\newcommand{\Hom}{\operatorname{Hom}}
\newcommand{\End}{\operatorname{End}}
\newcommand{\diag}{\operatorname{diag}}
\newcommand{\Sp}{\operatorname{Sp}}
\newcommand{\St}{\operatorname{St}}

\newcommand{\AS}{\operatorname{AS}}
\newcommand{\Fr}{\operatorname{Fr}}
\newcommand{\Res}{\operatorname{Res}}
\newcommand{\eps}{\varepsilon}

\newcommand{\vol}{\operatorname{vol}}
\newcommand{\Ad}{\operatorname{Ad}}
\newcommand{\frP}{\mathfrak P}
\newcommand{\frA}{\mathfrak A}
\definecolor{ink}{RGB}{23,47,67}
\newcommand{\Q}{\mathbb Q}
\newcommand{\F}{\mathbb F}
\newcommand{\Gal}{\operatorname{Gal}}
\newcommand{\tr}{\operatorname{tr}}

\newcommand{\sgn}{\operatorname{sgn}}
\newcommand{\ord}{\operatorname{ord}}

\newsavebox{\eqbox}
\newcommand{\fitmath}[2]{\begingroup
  \sbox{\eqbox}{$\displaystyle #2$}%
  \ifdim\wd\eqbox>#1\relax
    \resizebox{#1}{!}{\usebox{\eqbox}}%
  \else\usebox{\eqbox}\fi\endgroup}
\newcommand{\proofstep}[2]{\par\needspace{3\baselineskip}\smallskip
  \noindent\textup{(#1)}\enspace\textit{#2.}\enspace\ignorespaces}
\makeatletter
\newcommand{\equationalias}[1]{\ltx@label{#1}}
\makeatother
\makeatletter
\newcounter{chapter}

\renewcommand{\thepart}{\Roman{part}}

\@addtoreset{section}{chapter}
\renewcommand{\thesection}{\ifnum\c@chapter=0 I\else\thechapter.\arabic{section}\fi}

\def\toclevel@part{-1}
\def\toclevel@chapter{0}
\newif\ifpartopening
\renewcommand{\part}{\clearpage\partopeningtrue
  \@startsection{part}{0}{\z@}{.5\linespacing}{.85\linespacing}%
  {\normalfont\LARGE\bfseries\centering}}
\newcommand{\chapter}{\ifpartopening\partopeningfalse\else
  \par\needspace{14\baselineskip}\addvspace{1.7\linespacing}\fi
  \@startsection{chapter}{0}{\z@}{.6\linespacing}{.75\linespacing}%
  {\normalfont\large\bfseries\centering}}
\renewcommand*\l@part{\@tocline{-1}{11pt plus2pt}{0pt}{4.9em}{\large\bfseries}}
\renewcommand*\l@chapter{\@tocline{0}{5pt plus1pt}{.9em}{7em}{\bfseries}}
\renewcommand*\l@section{\@tocline{1}{1pt plus.3pt}{2em}{3.0em}{}}
\let\ordinarysectionentry\l@section
\newcommand{\IntroContents}{\setcounter{tocdepth}{2}\renewcommand*\l@subsection{\@tocline{2}{0pt}{1.1em}{2.6em}{}}\def\l@section{\@tocline{1}{5pt}{0pt}{2.3em}{\bfseries}}}
\newcommand{\MainContents}{\setcounter{tocdepth}{1}\let\l@section\ordinarysectionentry}
\makeatother

\newcommand{\runningguide}[1]{\markboth{#1}{#1}}
\makeatletter
\def\leftmark{\expandafter\@firstoftwo\botmark{}{}}
\makeatother
\AtBeginDocument{\setlength{\abovedisplayskip}{5pt plus 2pt minus 2pt}
\setlength{\belowdisplayskip}{5pt plus 2pt minus 2pt}
\setlength{\abovedisplayshortskip}{0pt plus 1pt}
\setlength{\belowdisplayshortskip}{3pt plus 1pt minus 1pt}
\setlength{\jot}{2pt}}

\title[Local constructions for $\mathrm{GL}_4$]{Local constructions for the local Langlands correspondence for $\mathrm{GL}_4$}
\author{Fukuhiro Ueda}
\address{Research Institute for Mathematical Sciences, Kyoto University, Kyoto, Japan}
\email{fueda@kurims.kyoto-u.ac.jp}
\date{16 December 2026}

\hypersetup{pdftitle={Local constructions for the local Langlands correspondence for GL(4)},pdfauthor={Fukuhiro Ueda}}
\begin{document}
\begin{abstract}
We give explicit, purely local constructions of the local Langlands
correspondence for $\GL_4$ in residue characteristic two. We use local
Fourier transformation in equal characteristic and compare characters
and quadratic restrictions in mixed characteristic. In the essentially
tame cases described by Bushnell and Henniart, we prove the local
factor identities directly. Over every nonarchimedean local field
we thus recover the irreducible Weil parameter from an extended
maximal simple type and conversely. The correspondence matches
central characters with determinants and preserves local factors
for twists of ranks one and two. These identities characterize the
correspondence, which we extend to all irreducible admissible
representations by the Langlands classification.
\end{abstract}
\maketitle
\tableofcontents

\clearpage
\makeatletter
\def\toclevel@section{-1}
\def\toclevel@subsection{0}
\makeatother
\addtocontents{toc}{\protect\IntroContents}
\section*{Introduction}\runningguide{Local constructions for \(\GL_4\)\qquad Introduction}
\begingroup\makeatletter\def\@currentlabel{I}\label{sec:introduction}\endgroup

Let $F$ be a nonarchimedean local field, with residue field $k$ of
cardinality $q$ and characteristic $p$, and fix a uniformizer $T$
of $F$. Laumon, Rapoport and Stuhler~\cite{LRS93} established the
local Langlands correspondence for $\GL_n(F)$ in positive
characteristic, and Harris and Taylor~\cite{HT01} and
Henniart~\cite{Hen00} established it in characteristic zero.
These proofs use global methods. In rank four we give a purely local
construction in both directions (Theorem~\ref{thm:main}). Starting
from an extended maximal simple type or an irreducible Weil
representation, we compute its partner and prove the local factor
identities directly, without globalizing the given representation
(see \S\ref{subsec:intro-assembly}).

Two problems have to be solved. Given an irreducible four-dimensional
representation $\Sigma$ of the Weil group $W_F$, one must write down
a subgroup of $\GL_4(F)$ and a representation of it from which the
supercuspidal partner of $\Sigma$ is induced. Conversely, given the
inducing representation, one must recover the action of $W_F$,
including that of a lift of Frobenius. We describe a supercuspidal
representation $\pi$ of $\GL_4(F)$ by an extended maximal
simple type $(J,\Lambda)$ in the sense of Bushnell--Kutzko \cite{BK}.
Thus $J$ is open and compact modulo the centre, $\Lambda$ is finite
dimensional and irreducible, and
\[
                   \pi\simeq\cInd_J^{\GL_4(F)}\Lambda.
\]
The answer to the first problem is thus the conjugacy class
of $(J,\Lambda)$. The Langlands classification then gives the
construction for every irreducible admissible representation
of $\GL_4(F)$.

Write $I_F$ and $P_F$ for the inertia and wild inertia subgroups of
$W_F$. In odd residue characteristic every irreducible constituent
of $\Sigma|_{P_F}$ is a character. In residue characteristic two a
constituent of $\Sigma|_{I_F}$ can remain irreducible on $P_F$, of
dimension two or four. If $\Sigma|_{I_F}$ has two or four
constituents, the stabilizer of one of them gives an unramified
extension and reduces the dimension. If there is just one, we first
choose a scalar twist $\Sigma_0$ of least Swan conductor $s$; the
same minimization can be performed on $\pi$. The integer $s$ is odd
or twice an odd integer. From this point the constructions in equal
characteristic and in mixed characteristic are different.

Over $k((T))$ we apply an inverse local Fourier transform to
$\Sigma_0$. The result is a representation of the Weil group of an
auxiliary local field $B$, of rank $|4-s|$. The odd part of this
rank gives the degree of a tame extension $E/B$, and over $E$ the
inducing datum is a character or a two-dimensional representation
$V$. We recover the extended type from $(E/B,V)$. In the opposite
direction the type gives this same pair, and the forward transform
of $\Ind_{W_E}^{W_B}V$ gives $\Sigma_0$.

Over a finite extension of $\mathbf Q_2$ we work in the given field and
its finite extensions. On a congruence subgroup the type acts by a
character defined by a matrix, which we call an ordinary coefficient
(\S\ref{subsec:intro-d2-reconstruction}). At odd $s$ such a
coefficient determines a quartic lattice chain, and one has to
transport the character on the field units when the coefficient is
changed. For $s=2m$ the useful extra datum is a quadratic
representation $\rho$ of $W_F$ minimizing
\[
                     \Sw(\Sigma_0\otimes\rho^\vee).
\]
Starting from a type, we find the same minimum by computing
conductors against quadratic tests. Fixing a minimizing test reduces
the inverse problem to recovering a polynomial and a character; the
value of that character on a uniformizer enters the comparison.
Moreover the conductor function determines the whole set of
minimizers, which allows us to compare two proposed inverses at the
same test (\S\ref{sec:intromixed}).

The compact restrictions of $\Lambda$ do not determine the full
extended type: an unramified twist can change its action on elements
of $J$ with nonzero determinant valuation. We normalize local
reciprocity by geometric Frobenius and choose a lift $\Phi_F$ whose
image in $W_F^{\rm ab}$ corresponds to $T$. For $z\in\C^\times$, let
$\unr_F(z)$ be the unramified character of $F^\times$ taking $T$ to
$z$. Twisting $\Lambda$ by $\unr_F(z)\circ\det$ multiplies
$\Lambda(g)$ by $z^{v_F(\det g)}$, where $v_F(T)=1$. The twist
leaves $\Lambda|_K$ unchanged for every compact subgroup $K$ of $J$,
because the image of $K$ under the continuous homomorphism
$v_F\circ\det:J\to\Z$ is a finite subgroup of $\Z$, hence zero.
Similarly, the Weil twist
$\Sigma\otimes\unr_F(z)$ leaves $\Sigma|_{I_F}$ unchanged and
multiplies $\Sigma(\Phi_F)$ by $z$.

Even the determinant and all character tests need not remove this
unramified ambiguity. The example in \S\ref{subsec:intro-theorem}
gives nonisomorphic representations $\Sigma$ and
$\Sigma\otimes\unr_F(-1)$ with the same determinant and the same
local factors after twisting by every character of $F^\times$;
their Frobenius operators differ by a sign. The construction
supplies a supercuspidal test $\tau$ of $\GL_2(F)$ such that
tensoring the two candidates with its Weil parameter gives opposite
epsilon factors. Comparison with the factor for $\pi\times\tau$ then
fixes the sign.

The Introduction is organized as follows. Theorem~\ref{thm:main} and
Table~\ref{tab:all-cases} in \S\ref{subsec:intro-theorem} give the
correspondence and its division into cases, and
\S\ref{subsec:intro-prior-work} explains the role of the rank-two
correspondence.
Sections~\ref{subsec:inertia-roadmap}--\ref{subsec:intro-fourier}
describe the reduction by inertia, unramified induction and the
three Fourier constructions in characteristic two, and
\S\ref{sec:intromixed} gives the corresponding construction over a
finite extension of $\mathbf Q_2$. Section~\ref{subsec:local-inputs}
explains what remains of a quartic integral when leading characters
cancel. We assemble the arguments in \S\ref{subsec:intro-assembly},
and \S\ref{subsec:comparison-guide} tabulates the conventions for
conductors and tests and describes the organization of the paper.

\subsection{The main theorem and its characterization}\runningguide{Introduction\quad\S\thesubsection\qquad The main theorem and its characterization}
\label{subsec:intro-theorem}

\subsubsection{Notation and conventions}

We consider smooth complex representations of general linear groups.
Let $H$ be a nonarchimedean local field. We write $\OO_H$, $\pp_H$, $k_H$ and
$v_H$ for its ring of integers, its maximal ideal, its residue
field and its normalized valuation, and we put $U_H^0=\OO_H^\times$
and $U_H^j=1+\pp_H^j$ for $j\ge1$. A quasi-character of $H^\times$
is a continuous character with values in $\C^\times$; it is called
tame if it is trivial on $U_H^1$, and unramified if it is trivial
on $U_H^0$. We write $I_H$ and $P_H$ for inertia and wild inertia in
$W_H$, and $\Phi_H$ for a lift of geometric Frobenius. We identify
quasi-characters of $H^\times$ with characters of $W_H$ by the
reciprocity convention fixed above. For $z\in\C^\times$, we write
$\unr_H(z)$ for the character of $W_H$ trivial on $I_H$ and taking
$\Phi_H$ to $z$, viewed also as a character of $H^\times$.

Let $\mathcal A_n^0(H)$ denote the set of isomorphism classes of
irreducible supercuspidal representations of $\GL_n(H)$, and
$\mathcal G_n^0(H)$ the set of isomorphism classes of irreducible
continuous $n$-dimensional complex representations of $W_H$ with
finite inertia image. We refer to the representations of the groups
$\GL_n(H)$ and to their types as the automorphic side, and to the
representations of Weil groups as the Weil side. A representation,
type or parameter on either side is called \emph{quadratic},
\emph{cubic} or \emph{quartic} if its rank is two, three or four.
The representations of $\GL_1(F)$ and $\GL_2(F)$ with which a
representation of $\GL_4(F)$ is paired in the local factors are
called \emph{tests}; by a \emph{quadratic test} we always mean a
supercuspidal representation of $\GL_2(F)$. A \emph{scalar twist}
by a quasi-character $\chi$ of $F^\times$ acts on the two sides by
\[
       \pi\longmapsto\pi\otimes(\chi\circ\det),
       \qquad \Sigma\longmapsto\Sigma\otimes\chi.
\]

Write $\Sw$ for the Swan conductor. For a
character $\chi$ of $H^\times$ and a finite-dimensional continuous representation
$V$ of $W_H$ with finite inertia image, our conductor conventions are
\[
 \begin{aligned}
 a_H(\chi)&=\min\{j\ge0:\chi|_{U_H^j}=1\},&
 \Sw_H(\chi)&=\max\{a_H(\chi)-1,0\},\\
 a_H(V)&=\dim V-\dim V^{I_H}+\Sw_H(V).
 \end{aligned}
\]
We omit the subscript when the field is clear. An irreducible $V$ on which wild inertia acts nontrivially has a
single positive upper ramification break $b$: the upper ramification
groups act trivially on $V$ above level $b$, but nontrivially at
level $b$. Then $\Sw(V)=b\dim V$.

Nonsupercuspidal tests, and the final extension of the correspondence,
require a nilpotent operator in addition to a Weil representation.
A Weil--Deligne representation over $F$ is a pair $(\rho,N)$, where
$\rho$ is a continuous
finite-dimensional complex representation of $W_F$ with finite
inertia image and $N$ is a nilpotent endomorphism of its space satisfying
\[
 \rho(w)N\rho(w)^{-1}=|w|_F N.
\]
Here $|\,\cdot\,|_F$ is the normalized absolute value, viewed also
as a Weil character, so $|T|_F=|\Phi_F|_F=q^{-1}$.
Frobenius semisimplicity means that $\rho(\Phi_F)$ is semisimple.

\subsubsection{The matching identities and the theorem}

Fix a nontrivial continuous additive character $\psi_F$ of $F$.
An irreducible representation of $\GL_n(F)$ is called \emph{generic}
if it admits a Whittaker model for the character
$u\mapsto\psi_F(\sum_i u_{i,i+1})$ of the upper unitriangular
subgroup. For an irreducible generic test $\tau$ of $\GL_r(F)$,
$r=1,2$, write $\rec_{r,F}(\tau)$ for its known Weil--Deligne
parameter: we use
local class field theory in rank one and the correspondence for
$\GL_2$ of \cite{BHGL2} in rank two, with its Weil--Deligne
extension to nonsupercuspidal representations. We use these
correspondences also over the auxiliary fields $H$ below. For a
supercuspidal test $\tau$, its parameter
$\rec_{r,F}(\tau)=(\rho,N)$ has $\rho$ irreducible and $N=0$.

We match $\pi\in\mathcal A_4^0(F)$ with
$\Sigma\in\mathcal G_4^0(F)$ by the identities
\begin{equation}
 \det\Sigma=\omega_\pi,\qquad
 \begin{aligned}
 L(s,\pi\times\tau)
   &=L(s,\Sigma\otimes\rec_{r,F}(\tau)),\\
 \eps(s,\pi\times\tau,\psi_F)
   &=\eps(s,\Sigma\otimes\rec_{r,F}(\tau),\psi_F).
 \end{aligned}
 \label{eq:matching-relation}
\end{equation}
Here $s$ is the complex variable of the local factors,
$\omega_\pi$ is the central character of $\pi$, and we view
$\det\Sigma$ as a character of $F^\times$. The automorphic factors
are the Rankin--Selberg local factors of \cite{JPSS}; on the Weil
side we use Artin $L$-factors and arithmetic epsilon factors, with
self-dual additive measures. We require these equalities as
functions of $s$ for every such test and every nontrivial $\psi_F$.
The dual identities are the same equalities with $(\pi,\Sigma)$
replaced by their contragredients $(\pi^\vee,\Sigma^\vee)$. As in
the opening paragraphs, the letter $s$ is also used for a minimal
Swan conductor; the meaning will be clear from the context.

\begin{theorem}
\label{thm:main}
Let $F$ be a nonarchimedean local field. With the local inputs
of \S\ref{sec:inputs}, the constructions in this paper define a
bijection
\[
 \rec_{4,F}:\mathcal A_4^0(F)\longrightarrow\mathcal G_4^0(F)
\]
with the following properties.
\begin{enumerate}
\item For every $\pi\in\mathcal A_4^0(F)$, the pair
$(\pi,\rec_{4,F}(\pi))$ satisfies \eqref{eq:matching-relation},
including the dual identities, for all irreducible generic tests of
ranks one and two. The bijection is uniquely determined by these
identities.
\item For every quasi-character $\chi$ of $F^\times$ and every
$\pi\in\mathcal A_4^0(F)$,
\[
 \rec_{4,F}\bigl(\pi\otimes(\chi\circ\det)\bigr)
       =\rec_{4,F}(\pi)\otimes\chi,
 \qquad
 \rec_{4,F}(\pi^\vee)=\rec_{4,F}(\pi)^\vee.
\]
\item The bijection extends, by the Langlands classification, to all
irreducible admissible representations of $\GL_4(F)$ and all
four-dimensional Frobenius-semisimple Weil--Deligne representations,
preserving the determinant and local-factor identities
(Proposition~\ref{rev-segments}). For this
extension the test parameter may be any Frobenius-semisimple
Weil--Deligne representation of dimension one or two, with its
associated Langlands quotient on the automorphic side.
\end{enumerate}
\end{theorem}

We prove Theorem~\ref{thm:main} in \S\ref{sec:assembly}. The
cases of the construction are listed in
Table~\ref{tab:all-cases}. For $p=2$ they are indexed by two
invariants, which can be computed on either side before the partner
is known
(\S\ref{subsec:inertia-roadmap}). The first is the number $d$ of
unramified self-twists. On the Weil side it is the number of
distinct inertia constituents; on the automorphic side it can be
read from a maximal simple type. The second, used when $d=1$, is the
minimum $s_{\min}$ of the Swan conductor under character twists. In
residue characteristic two this minimum is odd or twice an odd
integer, and in the even rows we write $s_{\min}=2m$ with $m$ odd.

\begin{table}[htbp]
\centering
\small
\setlength{\tabcolsep}{4pt}
\renewcommand{\arraystretch}{1.17}
\begin{tabular}{@{}>{\raggedright\arraybackslash}p{.272\linewidth}
                    >{\raggedright\arraybackslash}p{.404\linewidth}
                    >{\raggedright\arraybackslash}p{.244\linewidth}@{}}
\hline
Case & Construction & Principal results\\
\hline
$p\ne2$ & Admissible pairs and the correcting character &
Theorem~\ref{thm:oddnative}\\[3pt]
\multicolumn{3}{@{}l}{\emph{Equal characteristic two}}\\
$d=4$ or $2$ & Unramified induction from a character or a rank-two representation &
Theorems~\ref{rev-unr-exhaustion}, \ref{rev-period-complete}\\
 $d=1$, $s_{\min}$ odd & Tame induction of a character and local Fourier transformation &
Theorems~\ref{thm:odd-fourier-bijection}, \ref{rev-odd-scalar-comparison}, \ref{rev-odd-quadratic-comparison}\\
$d=1$, $s_{\min}=2$ & Recovery of the two residues and the Frobenius sign &
Theorem~\ref{rev-even-swan-two-comparison}\\
$d=1$, $s_{\min}=2m>2$ & A rank-two inducing representation and its scalar twist &
Theorem~\ref{rev-even-higher-comparison}\\[3pt]
\multicolumn{3}{@{}l}{\emph{Mixed characteristic with $p=2$}}\\
$d=4$ or $2$ & Unramified induction and recovery of the inducing orbit &
Theorem~\ref{thm:mixunr}\\
 $d=1$, $s_{\min}$ odd & Ordinary characters, change of coefficient and tame descent &
Theorem~\ref{thm:modd}\\
$d=1$, $s_{\min}=2m$ & Inversion at a minimizing quadratic test and determination of the signs &
Proposition~\ref{prop:fixedmark}, Theorems~\ref{thm:signs}, \ref{thm:medge}\\[3pt]
\hline
All supercuspidals & Recovery of scalar twists and uniqueness & Theorem~\ref{thm:main}, \S\ref{sec:assembly}\\
General Weil--Deligne parameters & Generalized Steinberg representations and Langlands quotients & Proposition~\ref{rev-segments}\\
\hline
\end{tabular}
\par\smallskip
\caption{Construction of the correspondence by cases.}
\label{tab:all-cases}
\end{table}

\subsubsection{Why tests of rank two are needed}

Jacquet's local converse conjecture was proved independently by
Jingsong Chai~\cite{Chai19} and by Jacquet and Liu~\cite[Theorem~1.3]{JL}.
In the latter formulation, an irreducible generic representation of
$\GL_n(F)$ is determined by its central character and its
Rankin--Selberg gamma factors
against irreducible generic tests of ranks $1\le r\le\lfloor n/2\rfloor$.
With the central character fixed, character tests therefore suffice
for uniqueness in ranks two and three, whereas in rank four the
theorem also involves tests of rank two. The nonsupercuspidal generic tests of
rank two are generic subquotients of normalized parabolic inductions
from two characters of $F^\times$, and their gamma factors with
$\pi$ are products of gamma factors for character twists of $\pi$.
The additional tests are therefore the quadratic tests, that is,
the supercuspidal representations of $\GL_2(F)$.

The relation
\[
 \gamma(s,\pi\times\tau,\psi_F)
   =\eps(s,\pi\times\tau,\psi_F)
       \frac{L(1-s,\pi^\vee\times\tau^\vee)}
            {L(s,\pi\times\tau)}
\]
holds on both sides of the correspondence with the respective
factors. If $\pi$ and $\tau$ are supercuspidal and have distinct ranks,
the two Euler factors are one, as are their Weil analogues
(Lemma~\ref{rev-unequal-ranks}). Thus it is the epsilon factor of
a quadratic test that can supply information missed by characters.

To show that these additional tests can be essential, we exhibit
two nonisomorphic Weil representations that all character tests
fail to distinguish. The example depends on conductor parity.
In residue characteristic two suppose $\Sigma|_{I_F}$ is irreducible and $\Sw(\Sigma)=2m$ for
some positive odd $m$. Its break $m/2$ cannot equal the integral
Swan conductor of any character $\chi$ of $F^\times$. Hence
Lemma~\ref{lem:unequal-breaks} gives
\[
 \Sw(\Sigma\otimes\chi)=\max\{2m,4\Sw(\chi)\}.
\]
Put $\eta=\unr_F(-1)$. Then
$\det(\Sigma\otimes\eta)=(\det\Sigma)\eta^4=\det\Sigma$, but
$\Sigma\otimes\eta\not\simeq\Sigma$. Indeed, suppose that
$\Sigma\simeq\Sigma\otimes\eta$ as $W_F$-representations.
Since $\eta|_{I_F}=1$, any such isomorphism commutes with
$\Sigma(I_F)$ and hence is scalar by Schur's lemma. But
$\eta(\Phi_F)=-1$, so a scalar isomorphism cannot respect the
action of $\Phi_F$.

Twisting a Weil representation $V$ by an unramified character
multiplies its epsilon factor by a power of the value of that
character at $\Phi_F$. The exponent is $a_F(V)$ plus a multiple of
$\dim V$ which depends on $\psi_F$. For $\eta$ and an
even-dimensional $V$ this gives
\[
\eps(s,V\otimes\eta,\psi_F)
=(-1)^{a_F(V)}\eps(s,V,\psi_F).
\]
Since $(\Sigma\otimes\chi)^{I_F}=0$, we have
$a_F(\Sigma\otimes\chi)=4+\Sw(\Sigma\otimes\chi)\in2\Z$.
Consequently
\[
 \eps(s,\Sigma\otimes\eta\otimes\chi,\psi_F)
   =\eps(s,\Sigma\otimes\chi,\psi_F)
                 \qquad\text{for every }\chi.
\]
The character-twisted Euler factors are all one, as noted above for
supercuspidal pairs of unequal ranks. Thus $\Sigma$ and
$\Sigma\otimes\eta$ have identical determinants and
character-twisted local factors, despite being nonisomorphic.

For a quadratic test $\tau$ with $\rho=\rec_{2,F}(\tau)$, the space
$(\Sigma\otimes\rho)^{I_F}\simeq\Hom_{I_F}(\Sigma^\vee,\rho)$
also vanishes: $\Sigma^\vee|_{I_F}$ is irreducible of dimension
four, whereas $\rho$ has dimension two. The breaks of $\Sigma$
and $\rho$ can coincide, allowing cancellation in
$\Sigma\otimes\rho$ to lower its Swan conductor to an \emph{odd}
integer. Since this tensor product has dimension eight and no inertia
invariants, its Artin conductor is $8+\Sw(\Sigma\otimes\rho)$ and is
then odd. The same unramified-twist formula consequently gives
\[
 \eps(s,(\Sigma\otimes\eta)\otimes\rho,\psi_F)
       =-\eps(s,\Sigma\otimes\rho,\psi_F).
\]
Take first $\operatorname{char}F=2$.
When $\Sw(\Sigma)=2$, the dual of the quadratic test in
Corollary~\ref{cor:swan-two-minimizing-pair} gives such an odd
tensor-product Swan conductor. For $\Sw(\Sigma)=2m>2$,
Lemma~\ref{rev-even-quadratic-fourier} supplies a test with the
same property. Comparing $\eps(s,\pi\times\tau,\psi_F)$ with
$\eps(s,\Sigma\otimes\rho,\psi_F)$ for this test, as described
in \S\ref{subsec:local-inputs}, determines whether $\Sigma$ or
$\Sigma\otimes\eta$ matches the given representation $\pi$.
Over a finite extension of $\mathbf Q_2$ the minimizing test
gives $2m+u$ with $u$ odd
(\S\S\ref{sec:marks}, \ref{sec:medge}). Thus the same sign is
detected in both characteristics.

To use this criterion on the automorphic side, we need a conductor
defined independently of $\rec_{4,F}$. Choose an additive character
$\psi^\circ$ of $F$ that is trivial on $\OO_F$ and nontrivial on
$T^{-1}\OO_F$. For a quartic supercuspidal representation $\pi$,
define its conductor exponent $a(\pi)$ by
\[
 \eps(s,\pi,\psi^\circ)=
   \eps(1/2,\pi,\psi^\circ)q^{a(\pi)(1/2-s)},
 \qquad \Sw(\pi)=a(\pi)-4.
\]
For a supercuspidal test $\tau$ of $\GL_2(F)$, define
$a(\pi\times\tau)$ by the analogous exponent in
$\eps(s,\pi\times\tau,\psi^\circ)$ and put
$\Sw(\pi\times\tau)=a(\pi\times\tau)-8$
(Definition~\ref{def:local-conductors}). The functional equation
therefore supplies the conductor parity needed for the sign comparison
before $\rec_{4,F}$ has been constructed.

The two directions of the bijection require different arguments.
For a fixed $\Sigma$, local converse identifies all the
supercuspidal representations $\pi$ obtained from different choices
in the construction. For a fixed $\pi$, we must recover $\Sigma$.
Here the conductors of pairs have a second use, besides the parity
criterion just described: they allow us to make the same minimizing
choices for two proposed parameters and then to apply a single
inverse. We give the general argument in
\S\ref{loc:separation} and carry it out in \S\ref{sec:glue}.

\subsection{The role of the rank-two correspondence}\runningguide{Introduction\quad\S\thesubsection\qquad The role of the rank-two correspondence}
\label{subsec:intro-prior-work}

\subsubsection{Earlier work and two new features in rank four}

Bushnell and Henniart~\cite{BH05,BH05II,BH10III} described the
essentially tame correspondence explicitly in terms of admissible
pairs. In rank four this covers all supercuspidal representations
when $p\ne2$. We use their parametrizations on both sides and prove
the local factor identities directly (see \S\ref{sec:inputs}).

Explicit results were also known in the wild case. When $p=2$,
the simple supercuspidal representations of $\GL_4(F)$ have Swan
conductor one and their Weil parameters are primitive. Bushnell
and Henniart~\cite{BHEpi14} characterized the parameters of
epipelagic representations and described their restriction to wild
inertia. Imai and Tsushima~\cite[Theorem~4.1]{ITSwan23} constructed
the Weil representations using the cohomology of Artin--Schreier
sheaves and identified them as the parameters of the corresponding
simple supercuspidal representations.

More generally, Bushnell and Henniart~\cite{BH14} reduced the
effective description of the correspondence to representations
irreducible on wild inertia. We use their algebraic induction of
types. For the wild problem we pass
between the two sides by local Fourier transformation in
characteristic two and by direct comparison of characters and
quadratic restrictions in mixed characteristic. We also compute the
local factors of unramifiedly induced quartic representations
against quadratic supercuspidal tests. Cancellation can leave a
lower-rank factor to be evaluated, and we compare these factors
independently of the rank-four correspondence.

Two features distinguish the quartic construction from the cubic
one \cite{UedaGL3}. An unramified inducing extension can have
degree strictly between one and the rank. Moreover, as the preceding
example shows, the determinant and all character twists can leave
the sign of Frobenius undetermined. The rank-two correspondence
enters in both questions, in different ways.

\subsubsection{\texorpdfstring{Where the correspondence for $\GL_2$ is used}{Where the correspondence for GL2 is used}}

Induction from an unramified extension of degree $d$ multiplies
dimension by $d$. Hence in prime dimension a nontrivial unramified
inducing degree must equal the dimension, and the inducing datum is
a character. For a quartic representation induced from the unramified
quadratic extension $F_2/F$, write $\Sigma_2$ for its two-dimensional
inducing representation of $W_{F_2}$.
The known correspondence gives
$\Pi=\rec_{2,F_2}^{-1}(\Sigma_2)$ on $\GL_2(F_2)$.
In the reverse construction, starting from a quartic $\pi$, we
must recover an extended type of $\Pi$ from $(J,\Lambda)$.
In some cases, a character defining that rank-two type is singled
out by its \emph{absence} from a restriction of $\Lambda$
(\S\ref{subsec:intro-d2-reconstruction}).

A second use of the correspondence for $\GL_2$ arises when
$\Sigma|_{I_F}$ is irreducible and its minimum Swan conductor is
even and greater than two. Inverse Fourier transformation of a
minimal twist $\Sigma_0$ gives a representation $R$ of $W_B$ for an
auxiliary field $B$, and recovering $(E/B,V)$ from
$R\simeq\Ind_{W_E}^{W_B}V$ then gives a two-dimensional $V$. The
extended type of $\rec_{2,E}^{-1}(V)$ supplies data for the quartic
type over $F$. Thus the correspondences over $F_2$ and $E$ supply
construction data. The quadratic tests of
\eqref{eq:matching-relation}, by contrast, are representations of
$\GL_2(F)$; they verify the local-factor identities and, when
necessary, select the unramified sign.

The Fourier description here concerns characteristic two.
For the analogous use of the correspondence for $\GL_2$ after a
ramified restriction in mixed characteristic see
\S\ref{sec:intromixed}.

\subsection{Reduction by the action of inertia}\runningguide{Introduction\quad\S\thesubsection\qquad Reduction by the action of inertia}
\label{subsec:inertia-roadmap}

\subsubsection{Inertia constituents and unramified self-twists}

An \emph{unramified self-twist} of a Weil representation $\Sigma$
is an unramified character $\chi$ such that
$\Sigma\otimes\chi\simeq\Sigma$. 
The number of these self-twists is controlled by the Frobenius
permutation of the irreducible constituents of $\Sigma|_{I_F}$.

Let $\Sigma\in\mathcal G_4^0(F)$. Its inertia image is finite,
so $\Sigma|_{I_F}$ is semisimple. For each distinct irreducible
constituent $\theta$, let $M_\theta$ be its isotypic subspace,
the sum of all copies of $\theta$ in the space of $\Sigma$.
Normality of $I_F$ implies that $\Sigma(\Phi_F)$ permutes these
subspaces. The sum over any one orbit is stable under inertia
and Frobenius, hence under $W_F$. Irreducibility of $\Sigma$
therefore forces a single orbit.

Let $d=d(\Sigma)$ be its length. The stabilizer of $M_\theta$ is
$W_{F_d}=\langle I_F,\Phi_F^d\rangle$, where $F_d/F$ is the
unramified extension of degree $d$. Proposition~\ref{prop:inertia}
uses the cyclic quotient $W_{F_d}/I_F$ to prove that $M_\theta$
is a single copy of $\theta$. The action of $W_{F_d}$ on this
subspace therefore gives a representation $\Sigma_d$ whose
restriction to inertia is irreducible. The $d$ Frobenius translates
of $M_\theta$ fill the space of $\Sigma$: this is exactly the
decomposition of the induced representation. Thus
\[
 d\in\{1,2,4\},\qquad
 \Sigma\simeq\Ind_{W_{F_d}}^{W_F}\Sigma_d,\qquad
 \dim\Sigma_d=4/d.
\]
Choosing another constituent selects a Frobenius translate of
$M_\theta$; the action on that subspace is obtained by the corresponding
Frobenius conjugation of the $W_{F_d}$-representation $\Sigma_d$.
Thus the choice of inertia constituent determines one member of a
$\Gal(F_d/F)$-orbit of inducing representations,
and every member induces to the same $\Sigma$.

The induction formula also determines the unramified self-twists.
For $\chi=\unr_F(z)$, the restriction $\chi|_{W_{F_d}}$ is trivial
exactly when $z^d=1$, since $\chi(\Phi_F^d)=z^d$. Under this condition,
\[
 \Sigma\otimes\chi
 \simeq\Ind_{W_{F_d}}^{W_F}
       (\Sigma_d\otimes\chi|_{W_{F_d}})
 \simeq\Sigma.
\]
Conversely, an isomorphism $\Sigma\simeq\Sigma\otimes\chi$ of
$W_F$-representations preserves the chosen $\theta$-isotypic subspace,
since $\chi|_{I_F}=1$. By multiplicity one and Schur's lemma, its
restriction to that subspace is multiplication by a nonzero scalar $c$.
Respecting the action of $\Phi_F^d$ therefore requires
\[
 c\,\Sigma_d(\Phi_F^d)=z^d\Sigma_d(\Phi_F^d)c,
\]
which forces $z^d=1$. Thus $d$ is both the degree of the unramified
inducing extension and the number of unramified self-twists of $\Sigma$.

On the automorphic side, define the corresponding count for a quartic
supercuspidal representation $\pi$ by
\[
 t(\pi)=\#\{\chi\text{ unramified}:\;
             \pi\otimes(\chi\circ\det)\simeq\pi\}.
\]
One can compute $t(\pi)$ directly from a maximal simple type.
For a positive-level type, let $n$ be the level of its defining
simple stratum and $e$ the period of its lattice chain. The depth
of $\pi$ is $n/e$ (Lemma~\ref{lem:quartic-analytic-swan-depth}).
At depth zero, the type comes from a cuspidal representation of $\GL_4(k)$,
inflated along the reduction map $\GL_4(\OO_F)\to\GL_4(k)$,
and $t(\pi)=4$. At positive depth, the stratum matrix
$\beta$ generates the type field $F[\beta]\subset\End_F(F^4)$, and
$t(\pi)=4/e(F[\beta]/F)$, where $e(F[\beta]/F)$ is the ramification
index (Proposition~\ref{prop:quartic-automorphic-self-twists}).

\subsubsection{Odd residue characteristic}

If $p$ is odd, the admissible pairs of \S\ref{sec:oddres} treat all
values of $d$ together. At positive minimum depth the last
nontrivial ramification group gives either four distinct characters
or an orbit of two characters, each occurring twice. In the latter
case the stabilizer acts on a leading space of dimension two, and
the calculation on the automorphic side must recover the
corresponding rank-two type, including its central action. The
choice of leading space is immaterial, since conjugating the space
conjugates the inducing data. This explains the two stages of the
proof in Chapter~\ref{ch:odd-residue}:
\S\ref{loc:odd-construction} gives the construction from the leading
character, and \S\ref{loc:signed-quadratic} completes the comparison
for the repeated orbit of two characters. Together with the
depth-zero calculation this proves Theorem~\ref{thm:oddnative}. All
the operations take place in the valuation ring, its residue field
and tame extensions, so the same construction applies in both
characteristics.

\subsubsection{Scalar twists when inertia acts irreducibly}

For the remainder of this subsection suppose that $p=2$. The
constructions match Weil representations with $d(\Sigma)=d$ to
automorphic representations with $t(\pi)=d$. For $d=4$ or $2$ we use
the known correspondence in rank $4/d$ over $F_d$ and algebraic
induction to $F$ (\S\ref{subsec:intro-unramified}). It remains to
treat $d(\Sigma)=1$ and $t(\pi)=1$, and the first step in this case
is scalar minimization.

Let $\chi$ be a quasi-character of $F^\times$, also viewed as a
character of $W_F$ by reciprocity. Twisting $\Sigma$ by $\chi$
replaces each inertia constituent $\theta$ by
$\theta\otimes\chi|_{I_F}$. This bijection preserves the Frobenius
permutation of the constituents, so $d(\Sigma\otimes\chi)=d(\Sigma)$.
Similarly, $\pi$ and $\pi\otimes(\chi\circ\det)$ have the same
unramified self-twists: the common factor $\chi\circ\det$ cancels
from the defining isomorphism. Hence $t(\pi)$ is unchanged.
We can therefore minimize Swan conductor by scalar twisting while
remaining in the cases $d(\Sigma)=1$ and $t(\pi)=1$:
\[
 \begin{aligned}
 s_{\min}(\Sigma)&=\min_\chi\Sw(\Sigma\otimes\chi),\\
 s_{\min}(\pi)&=\min_\chi\Sw\bigl(\pi\otimes(\chi\circ\det)\bigr).
 \end{aligned}
\]
A representation is \emph{scalar-twist minimal} if no scalar twist
has smaller Swan conductor.

On the Weil side, $d(\Sigma)=1$ implies that $\Sigma|_{P_F}$
is irreducible (Proposition~\ref{prop:tame-split}).
Every scalar twist $\Sigma\otimes\chi$ still has irreducible
four-dimensional restriction to $P_F$, so $P_F$ cannot act
trivially on it. Hence $s_{\min}(\Sigma)>0$.
The unique ramification break of $\Sigma$ is $\Sw(\Sigma)/4$.
If it is integral, a scalar twist lowers this break
(Proposition~\ref{prop:scalar-untwist-integral}).
If it is nonintegral, it differs from the integer $\Sw(\chi)$
for every character $\chi$, and $\Sigma\otimes\chi$ has break
$\max\{\Sw(\Sigma)/4,\Sw(\chi)\}$ (Lemma~\ref{lem:unequal-breaks}).
A scalar-twist minimal $\Sigma$ therefore has positive, nonintegral
break; equivalently,
$s_{\min}(\Sigma)>0$ and $4\nmid s_{\min}(\Sigma)$
(Proposition~\ref{rev-twist-minimal}).

On the automorphic side, $t(\pi)=1$ excludes depth zero, where
$t(\pi)=4$. For a type with stratum parameter $\beta$, the type
field $D=F[\beta]$ is totally ramified of degree four, so its
lattice chain has period four. The conductor formula gives
$\Sw(\pi)=4\operatorname{depth}(\pi)$.
If a scalar-twist minimal $\pi$ had integral depth $h$, then
$T^h\beta$ would be a unit of $\OO_D$ with residue in $k_D=k$.
The equal residue fields allow the leading term of $\beta$ to
be matched by a scalar in $F$. A scalar twist cancelling
that term would lower the depth, contradicting minimality.
Hence $s_{\min}(\pi)>0$ and $4\nmid s_{\min}(\pi)$
(Lemmas~\ref{lem:quartic-analytic-swan-depth}
and~\ref{rev-even-automorphic-minimum}).

Suppose we construct $\pi_0$ for a minimal twist
$\Sigma_0=\Sigma\otimes\chi_{\min}$. We then assign to $\Sigma$ the
representation $\pi=\pi_0\otimes(\chi_{\min}^{-1}\circ\det)$.
To make this independent of $\chi_{\min}$, the comparison theorems
listed in \S\ref{subsec:intro-five-cases} below establish the
central-character and local-factor identities for the pairs
$(\Sigma_0\otimes\eta,\pi_0\otimes(\eta\circ\det))$,
for all quasi-characters $\eta$ of $F^\times$.
Taking $\eta=\chi_{\min}^{-1}$ gives the required identities for
$(\Sigma,\pi)$. Any choice of $\chi_{\min}$ therefore gives the
same central character and gamma factors against all generic
tests of ranks one and two, and local converse
\cite[Theorem~1.3]{JL} makes the resulting $\pi$ unique.

\subsubsection{The five cases in residue characteristic two}
\label{subsec:intro-five-cases}

The possible minimum Swan conductors are odd, equal to two,
or greater than two and congruent to two modulo four.
In the rest of this subsection and in
\S\S\ref{subsec:intro-unramified}--\ref{subsec:intro-fourier} we
describe the construction when $F=k((T))$ and
$\operatorname{char}k=2$; the construction in mixed characteristic
is the subject of \S\ref{sec:intromixed}.
For the Weil-to-automorphic construction, put
$s=\Sw(\Sigma_0)=s_{\min}(\Sigma)$.
The normalized inverse local Fourier transform used in
\S\ref{subsec:intro-fourier} sends $\Sigma_0$ to a representation
$R$ of $W_B$, where $B$ is the auxiliary local field of that
transform. Its restriction $R|_{I_B}$ is irreducible, and its rank is
\[
                  n_R=|4-s|.
\]
By Lemma~\ref{lem:canonical-tame-induction},
$R\simeq\Ind_{W_E}^{W_B}V$, where $E/B$ is totally tamely
ramified, $[E:B]$ is the odd part of $n_R$, and $V$ is a
representation of $W_E$. The pair $(E/B,V)$ is determined up to
$W_B$-conjugacy. The induction formula gives
$\dim V=n_R/[E:B]$.
For odd $s$, $[E:B]=n_R$ and $V$ is a character.
For $s=2m>2$ with $m$ odd, $n_R=2(m-2)$ and $[E:B]=m-2$,
so $V$ has dimension two. For $s=2$, $E=B$ and $V=R$ is already
two-dimensional. Thus the inducing representation $V$ has dimension
one or two, even when $R$ has dimension greater than four.
These three cases, together with the unramified cases $d=4$ and
$d=2$, give the following five constructions.
\begin{enumerate}
\item \emph{The case \(d=4\).} Algebraic induction is applied to the
character \(\nu_4^{-1}\Sigma_4\) of \(F_4^\times\), where
\(\nu_4=\unr_{F_4}(-1)\). The comparison is
Theorem~\ref{rev-unr-exhaustion} in
Chapter~\ref{part:unramified-quartic}.
\item \emph{The case \(d=2\).} One induces an extended type of \(\rec_{2,F_2}^{-1}(\Sigma_2)\), as in
Theorem~\ref{rev-period-complete} of
Chapter~\ref{part:unramified-quadratic}.
\item \emph{The case \(d=1\) with \(s\) odd.} The pair \((E/B,V)\),
with \(V\) a character of \(W_E\), supplies the quartic extended
type; Theorems~\ref{rev-odd-scalar-comparison}
and~\ref{rev-odd-quadratic-comparison} in
Chapter~\ref{part:odd-inertia} give the factor identities.
\item \emph{The case \(d=1\) with \(s=2\).} The rank-two Fourier
output \(R\) determines the quartic type, and quadratic tests fix
its remaining unramified twist
(Theorem~\ref{rev-even-swan-two-comparison},
Chapter~\ref{part:swan-two}).
\item \emph{The case \(d=1\) with \(s=2m>2\) and \(m\) odd.} Write
\(V=V_0\otimes\lambda\), where \(V_0\) is scalar-twist minimal
and \(\lambda\) is a character of \(W_E\). The character \(\lambda\)
and an extended type of \(\rec_{2,E}^{-1}(V_0)\) give
\((J,\Lambda)\). A quadratic test constructed from these data fixes
the remaining sign of \(\Lambda(Y)\), where \(Y\) is a uniformizer
of the quartic type field. This is
Theorem~\ref{rev-even-higher-comparison} in
Chapter~\ref{part:higher-even}.
\end{enumerate}

\subsection{Unramified induction and recovery of the inducing type}\runningguide{Introduction\quad\S\thesubsection\qquad Unramified induction and recovery of the inducing type}
\label{subsec:intro-unramified}

In this subsection $p=2$, and for $d=2,4$ we put $r=4/d$. The
comparisons are described for $F=k((T))$; for mixed characteristic
see \S\ref{sec:intromixed}. We write
$\operatorname{ind}^{\mathrm{alg}}_{F_d/F}$ for the algebraic
induction of \cite[\S5]{BH14}. Here we apply it to an extended type of a representation of
$\GL_r(F_d)$ with no nontrivial unramified self-twist and with
Galois orbit of size $d$. The construction produces a type of
$\GL_4(F)$ and then compactly induces that type. To reverse it,
regard the underlying $F$-space as $F_d^r$, so that the centralizer
of $F_d^\times$ is $\GL_r(F_d)$. The inverse construction studies
$\Lambda|_{J\cap\GL_r(F_d)}$ to extract the inducing type up to
conjugacy.

The inducing data on the two sides differ by an unramified character
$\nu_d$ of $F_d^\times$, where $\nu_2=1$ and $\nu_4=\unr_{F_4}(-1)$:
if $\pi=\operatorname{ind}^{\mathrm{alg}}_{F_d/F}\Pi$, the
corresponding parameter is
$\Ind_{W_{F_d}}^{W_F}(\nu_d\otimes\rec_{r,F_d}(\Pi))$.
The determinant explains this correction.
For an $r$-dimensional representation $A$ of $W_{F_d}$, view
$\det A$ as a quasi-character of $F_d^\times$ by reciprocity. Then
\[
 \det\Ind_{W_{F_d}}^{W_F} A
 =\unr_F\bigl((-1)^{r(d-1)}\bigr)\,
       (\det A)|_{F^\times}.
\]
The sign comes from Frobenius permuting the $d$ cosets, with
each coset contributing $r$ dimensions. The central character of the algebraically induced representation is
the restriction to $F^\times$ of the inducing representation's
central character. For $d=4$ the sign is $-1$, and
$\nu_4=\unr_{F_4}(-1)$ restricts to $\unr_F(-1)$ because $T$
is a uniformizer in both fields. Thus replacing the inducing
character by $\nu_4^{-1}\Gamma$ gives the central character
required by $\det\Ind_{W_{F_4}}^{W_F}\Gamma$.
For $d=2$ the exponent is $2$, so no correction is needed and
$\nu_2=1$.

\subsubsection{\texorpdfstring{The inducing character for $d=4$}{The inducing character for d=4}}

Let $L=F_4$ and write $\Gamma$ for the quasi-character of
$L^\times$ corresponding to $\Sigma_4$ by reciprocity. It is
\emph{regular}, meaning that its $\Gal(L/F)$-orbit
has length four. As $\Gamma$ ranges over regular characters,
Proposition~\ref{prop:unramified-candidate-bijection} pairs the
representations with four unramified self-twists on the two sides by
\[
 \Sigma_\Gamma=\Ind_{W_L}^{W_F}\Gamma,\qquad
 \pi_\Gamma=
 \operatorname{ind}^{\mathrm{alg}}_{L/F}(\nu_4^{-1}\Gamma).
\]
Regularity makes $\Sigma_\Gamma$ irreducible, and the
isomorphism classes of both representations depend only on
the Galois orbit of $\Gamma$.
Conversely, if the inducing character recovered from the quartic
type is $\theta$ on $\GL_1(L)=L^\times$, then
$\Gamma=\nu_4\theta$. In particular $\omega_{\pi_\Gamma}(T)=-\Gamma(T)$.
Proposition~\ref{prop:unramified-quartic-character-comparison}
establishes the character-twist identities with this normalization.

For the factor comparison, let $\tau$ be a quadratic test and
put $\rho=\rec_{2,F}(\tau)$. Write $K=F_2$ and let $\sigma$
generate $\Gal(K/F)$. We call the test
\emph{unramified} if
\[
 \rho\simeq\Ind_{W_K}^{W_F}\eta,\qquad
 \eta^\sigma=\eta\circ\sigma\ne\eta,
\]
where $\eta$ is a quasi-character of $K^\times$. The adjective
refers to the extension $K/F$. We call the remaining tests
\emph{ramified}. For these, $\rho|_{I_F}$ is irreducible.

For an unramified test, the restriction of $\rho$ to $W_L$
is the sum of the characters $\eta\circ N_{L/K}$ and
$\eta^\sigma\circ N_{L/K}$. The projection formula therefore expresses
$\Sigma_\Gamma\otimes\rho$ as the direct sum of the representations
induced from the two products of $\Gamma$ with these characters. In one product,
the leading characters on a principal-unit quotient may cancel,
lowering its conductor. We return to the resulting lower-rank
factor in \S\ref{subsec:intro-quadratic-difficulties}.

For a ramified test, a different reduction separates the breaks.
First write $\Gamma=\Gamma_0(\zeta\circ N_{L/F})$, where
$N_{L/F}$ is the field norm and $\zeta$ is a quasi-character of
$F^\times$ chosen to minimize $m=\Sw(\Gamma_0)$. Weil induction and algebraic induction commute with scalar twists,
so the factors for $\Gamma$ and $\tau$ are those for $\Gamma_0$
and $\tau\otimes(\zeta\circ\det)$. Write
\[
 \tau\otimes(\zeta\circ\det)=\tau_0\otimes(\chi\circ\det)
\]
where $\chi$ is a quasi-character of $F^\times$ and
$\rec_{2,F}(\tau_0)$ is scalar-twist minimal. Its break $b_0$
lies in $\tfrac12+\Z_{\ge 0}$, whereas $m$ and
$h=\Sw(\chi)$ are integers; in particular $h\ne b_0$ and
$m\ne b_0$.
If $h<b_0$, the twist leaves the minimal break $b_0$ unchanged.
If $b_0<h\le m$, transfer $\chi$ back to $\Gamma_0$. The product
$\Gamma_0(\chi\circ N_{L/F})$ still has Swan conductor $m$:
for $h<m$ its leading character is unchanged, and at $h=m$
cancellation would contradict the minimizing choice of $\zeta$.
These two cases leave the distinct breaks $m$ and $b_0$.
The only remaining case is $h>\max\{b_0,m\}$, where $\chi$
has larger break than both $\Gamma_0$ and $\rec_{2,F}(\tau_0)$
(Proposition~\ref{rev-unr-scalar-dominant}).
Theorem~\ref{rev-unr-exhaustion} combines these comparisons
with the character and unramified tests to give
\eqref{eq:matching-relation} for all representations with $d=4$.

\subsubsection{\texorpdfstring{Recovery of the inducing representation over $F_2$ for $d=2$}{Recovery of the inducing representation over F2 for d=2}}
\label{subsec:intro-d2-reconstruction}

Keep $K=F_2$, and let $k_2$ be its residue field. Starting from
$\Sigma\simeq\Ind_{W_K}^{W_F}\Sigma_2$ with $d(\Sigma)=2$, put
\[
 \Pi=\rec_{2,K}^{-1}(\Sigma_2),\qquad
 \pi=\operatorname{ind}^{\mathrm{alg}}_{K/F}\Pi.
\]
Conversely $\pi$ determines the Galois orbit $\{\Pi,\Pi^\sigma\}$
(Proposition~\ref{prop:unramified-candidate-bijection}).
The problem is to recover a member of this orbit from an extended
type $(J,\Lambda)$ with $\pi\simeq\cInd_J^{\GL_4(F)}\Lambda$.
Choose a representative of the type in the algebraic induction
presentation on $K^2$, regarded as a four-dimensional $F$-space.
The centralizer of $K^\times$ in the $F$-linear automorphism group
$\GL_F(K^2)$ is $\GL_2(K)$. The inducing type has group
\[
                      C=J\cap\GL_2(K).
\]
The scalar character of $\Lambda$ on a suitable congruence subgroup
has the form $1+Y\mapsto\psi_F(\tr(\beta Y))$,
where $\tr$ denotes matrix trace. Such a matrix
$\beta$ is an \emph{ordinary coefficient}
(Definition~\ref{def:ordinary-coefficient}).

We describe the recovery at a half-integral minimum break of
$\rec_{2,K}(\Pi)$ under twists by characters of $W_F$ restricted
to $W_K$. Write this minimum as $a-\tfrac12$, with $a\ge1$.
The type supplies a uniformizer $X$ of a ramified quadratic
extension $K[X]$ of $K$, with $K[X]^\times\subset C$, such that
$\beta=T^{-a}X$. The leading residue $\overline{X^2/T}$ lies in
$k_2$. If it lies outside $k$, the coefficient is \emph{primitive}:
$\Lambda$ is a character, and we take $\Lambda_K=\Lambda|_C$.

If the leading residue lies in $k$, approximate $\beta$ by an
element of a quadratic field $E/F$. To measure the part of the
type not accounted for by this approximation, twist the type on
the centralizer $\GL_2(E)$ of $E$ by the inverse determinant
character contributed by the approximation. Let $R_E$ be the
supercuspidal representation of $\GL_2(E)$ compactly induced
from the remaining extended type, choosing the scalar twist over
$E$ to minimize its Swan conductor. The \emph{derived Swan
conductor} is $u=\tfrac12\Sw(R_E)$
(Definition~\ref{def:rev-period-derived-swan}). The factor $1/2$
reflects induction of the residual character from the unramified
quadratic extension of $E$, which doubles its Swan conductor.
Thus $u$ is the Swan conductor of that inducing character.

For positive odd $u$, restriction again gives
$\Lambda_K=\Lambda|_C$
(Proposition~\ref{rev-period-extraction}). For even $u$, write
$C^1$ for the maximal normal pro-$2$ subgroup of $C$. The action of
\[
                  D=F^\times\langle X\rangle C^1
\]
in $\Lambda$ is scalar, given by a character $\lambda_D$
(Proposition~\ref{rev-period-normalizer} and
Lemma~\ref{rev-period-scalar-x}). The inducing character must
extend $\lambda_D$. Such extensions differ by characters of
$C/D\simeq k_2^\times/k^\times$. Among these $q+1$ extensions,
we seek the characters absent from $\Lambda|_C$.
For positive even $u$, twisting $\Lambda|_C$ by the inverse
of any one extension of $\lambda_D$ makes $D$ act trivially,
so the resulting $q$-dimensional representation descends to
$C/D$. Its trace has absolute value one away from the identity.
Write $m_\chi$ for the multiplicity of the extension $\chi$ in
$\Lambda|_C$. Character orthogonality gives
\[
 \sum_\chi m_\chi^2=\frac{q^2+q}{q+1}
       =q=\sum_\chi m_\chi.
\]
Each $m_\chi$ is a nonnegative integer, so the
equality forces $m_\chi\in\{0,1\}$; precisely one of the $q+1$
extensions is missing (Lemmas~\ref{rev-omitted-weight}
and~\ref{rev-period-torus}). Algebraic induction obtains
$\Lambda|_C$ by tensoring the inducing character with a
representation of $C/D$ normalized to omit the trivial character.
Hence the inducing character itself is the omitted extension
(Proposition~\ref{rev-period-extraction}).
When $\beta$ already lies in the quadratic approximation field $E$
and $u=0$ (the repeated-coefficient case), the corresponding
calculation restricts a cuspidal representation of $\GL_2(k)$
to its nonsplit torus $k_2^\times$. It gives two missing
residue characters exchanged by Frobenius
(Lemma~\ref{rev-period-green}). Lifting them to $C$ with the fixed
action $\lambda_D$ on $D$ gives the two Galois-conjugate inducing
types. Either choice gives the same Galois orbit of inducing
representations. In both cases with even $u$ we take a missing
character for $\Lambda_K$.

In each case we obtain
\[
 \Pi=\cInd_C^{\GL_2(K)}\Lambda_K,\qquad
 \Sigma=\Ind_{W_K}^{W_F}\rec_{2,K}(\Pi).
\]
Replacing $\Pi$ by $\Pi^\sigma$ gives the same Weil representation
up to isomorphism. Theorem~\ref{rev-period-complete} establishes the
factor identities for all representations with $d=2$, including integral minima.

\subsection{The three constructions when inertia acts irreducibly}\runningguide{Introduction\quad\S\thesubsection\qquad The three constructions when inertia acts irreducibly}
\label{subsec:intro-fourier}

In this subsection $F=k((T))$ and $\operatorname{char}k=2$. We take
$t(\pi)=1$ on the automorphic side and $d=1$ on the
Weil side. In either direction we start with a scalar-twist
minimal representative and write $s=s_{\min}$ for its Swan
conductor. Each quartic type used below supplies a field and a coefficient
$\beta$ in that field. The type field may be inseparable over
$F$. Induction from its Weil group has rank multiplier equal
to the separable degree, so it need not produce rank four.
For $s$ odd or $s=2m>2$, we instead use $b=T\beta$ to view the
type field as an extension of an auxiliary field $B$ over which
tame induction is available. Local Fourier transformation of
the resulting $W_B$-representation then produces a representation
of $W_F$.
In the reverse direction the auxiliary extension is recovered
first, so we must reconstruct the embedding of $F$ in the type
field as well as the type itself. At $s=2$, two residues
extracted from $T\beta$ suffice to specify the type up to tame
twist.

Write $q=2^f$ and fix a nontrivial additive character
$\Psi:k\to\C^\times$. For $H=k((u))$ we take $v_H(u)=1$ and
$\Res_H(\sum_j a_j u^j\,du)=a_{-1}$. For the explicit comparisons
we now specialize to the logarithmic additive character
\[
 \psi_F(y)=\Psi\bigl(\Res_F(y\,dT/T)\bigr)
          =\Psi([T^0]y),
\]
where $[T^0]y$ denotes the constant coefficient
(Definition~\ref{def:logarithmic-character}). For $a\in H$,
the Artin--Schreier character $\AS_{\Psi,H}(a)$
of $W_H$ is given via local reciprocity by
\[
 \AS_{\Psi,H}(a)(z)
    =\Psi\bigl(\Res_H(a\,dz/z)\bigr)
                         \qquad(z\in H^\times).
\]
Over a constant-field extension we compose $\Psi$ with the
residue-field trace.

Fix a prime $\ell\ne2$ and an identification
$\overline{\mathbf Q}_\ell\simeq\C$. We use Laumon's local Fourier
functors \cite{Laumon} with their arithmetic Weil actions
(Definition~\ref{def:local-fourier-functors}). The two functors below
take representations of $W_B$ to representations of $W_F$, using
the Artin--Schreier kernel defined by $\Psi$ and phase $b/T$. Their superscripts
give the source point in the $b$-coordinate and the target point
in the $1/T$-coordinate. For input of rank $N$ and Swan conductor
$S$, both output representations have Swan conductor $S$.
The functor $\mathcal F^{(0,\infty)}_\Psi$ takes input over
$B=k((b))$ and has output rank $N+S$; the functor
$\mathcal F^{(\infty,\infty)}_\Psi$ takes input over
$B=k((b^{-1}))$ and has output rank $S-N$.
The second functor requires all input breaks to exceed one.
Thus to obtain rank four with Swan conductor $s$, we need
rank $4-s$ at zero for $s<4$ and rank $s-4$ at infinity for
$s>4$. The unramified factors below specify the Frobenius
normalization of these transforms.

\subsubsection{\texorpdfstring{A character over a tame extension for odd $s_{\min}$}{A character over a tame extension for odd s min}}

\emph{Automorphic to Weil.}
Choose an extended simple type $(J,\Lambda)$ for $\pi$.
Lemma~\ref{lem:quartic-odd-type-exhaustion} supplies a coefficient
$\beta\in\End_F(F^4)$ such that $E=F[\beta]$ is
totally ramified of degree four, $E^\times\subset J$ and
$v_E(\beta)=-s$. Here $\Lambda$ is one-dimensional. Its
restriction $\xi_{\mathrm{odd}}$ to $E^\times$ satisfies, for
$j=(s+1)/2$,
\[
 \xi_{\mathrm{odd}}(1+x)
   =\Psi\bigl(\Res_E(\beta x\,dT/T)\bigr)
       \qquad(x\in\pp_E^j).
\]
For inseparable $E/F$ one has $dT=0$, so the displayed
condition says that $\xi_{\mathrm{odd}}$ is trivial on these
deep units. In all cases it specifies only
$\xi_{\mathrm{odd}}|_{1+\pp_E^j}$. The construction
uses the full character of $E^\times$, including its value on
a uniformizer; unit restrictions alone cannot recover an
unramified twist
(Definition~\ref{def:odd-Fourier-data}).

Put $b=T\beta$. Since $v_E(T)=4$, we have $v_E(b)=4-s$.
Take $B=k((b))$ for $s<4$ and $B=k((b^{-1}))$ for $s>4$.
In either case its uniformizer has valuation $|4-s|$ in $E$,
and both fields have residue field $k$. Thus $E/B$ is totally
ramified of degree $e_{\mathrm{FT}}=|4-s|$. This degree is odd,
hence the extension is tame despite the possible inseparability
of $E/F$ (Lemma~\ref{lem:fourier-tame-extension}). Regard characters
of $E^\times$ as characters of $W_E$ by reciprocity and put
\[
 \xi_{\mathrm{FT}}
      =\xi_{\mathrm{odd}}\AS_{\Psi,E}(-\beta),
 \qquad R=\Ind_{W_E}^{W_B}\xi_{\mathrm{FT}}.
\]
On $1+x$, the Artin--Schreier correction contributes
$\Psi(\Res_E(-\beta\,dx/(1+x)))$.
For $x\in\pp_E^j$ this equals
$\Psi(\Res_E(-\beta\,dx))$, because
the coefficient of $\beta x\,dx/(1+x)$ with respect to any
uniformizer has valuation at least
$-s+2j-1=0$, so its residue is zero.
Using $\Res_E(d(\beta x))=0$ to replace
$-\beta\,dx$ by $x\,d\beta$ under the residue, we obtain
\[
 \xi_{\mathrm{FT}}(1+x)
  =\Psi\bigl(\Res_E(x(\beta\,dT/T+d\beta))\bigr)
  =\Psi\bigl(\Res_E(x\,db/T)\bigr).
\]
Thus the corrected deep-unit character is represented by the
differential $db/T$. The reverse construction below uses such
a differential to recover the embedding of $F$.
Lemma~\ref{lem:odd-inducing-conductor} gives Swan conductor $s$
for $\xi_{\mathrm{FT}}$; totally ramified tame induction preserves
this Swan conductor, so $\Sw(R)=s$.
Proposition~\ref{prop:odd-fourier-construction} also shows
that $R|_{I_B}$ is irreducible.

Let $\mathcal F_s=\mathcal F^{(0,\infty)}_\Psi$ for $s<4$
and $\mathcal F_s=\mathcal F^{(\infty,\infty)}_\Psi$ for $s>4$. In the latter case the break of $R$
is $s/(s-4)>1$. Since $R$ has rank $e_{\mathrm{FT}}$, the formula
\[
 \Sigma=\unr_F(\mathfrak c_s)\otimes\mathcal F_s(R),
 \qquad
 \mathfrak c_s=-(-1)^{f((s+4)^2-1)/8}q^{-1/2}
\]
defines a representation of rank four. Proposition~\ref{prop:odd-fourier-construction} shows that $\Sigma$ has
an irreducible restriction to $I_F$ and Swan conductor $s$.

\emph{Weil to automorphic.}
Given $\Sigma$, apply the arithmetic quasi-inverse of
$\mathcal F_s$ to $\Sigma\otimes\unr_F(\mathfrak c_s)^{-1}$.
The resulting representation $R$ of $W_B$ has rank
$e_{\mathrm{FT}}$, Swan conductor $s$ and irreducible inertia
restriction. Lemma~\ref{lem:canonical-tame-induction} therefore
recovers, up to $W_B$-conjugacy, a totally tamely ramified extension
$E/B$ and a character $\xi_{\mathrm{FT}}$ of $W_E$ with
$R\simeq\Ind_{W_E}^{W_B}\xi_{\mathrm{FT}}$, including the Frobenius
action. The embedding of $F$ in $E$ remains to be constructed.

Put $j=(s+1)/2$ and choose a uniformizer $u$ of $E$. By
Proposition~\ref{prop:odd-fourier-inverse}, a differential
$\Omega=h(u)\,du$ with $v_E(h)=-s-1$ represents the character
on deep units, in the sense that
\[
 \xi_{\mathrm{FT}}(1+x)
       =\Psi\bigl(\Res_E(x\Omega)\bigr)
                        \qquad(x\in\pp_E^j).
\]
The deep-unit restriction need not determine $\Omega$ uniquely.
Choose such a representative and set
\[
 T_*:=db/\Omega,\qquad
 \beta=b/T_*,\qquad
 \xi_{\mathrm{odd}}
       =\xi_{\mathrm{FT}}\AS_{\Psi,E}(\beta).
\]
The quotient of the two nonzero differentials $db$ and $\Omega$
is an element of $E$. Indeed $v_E(db/du)=3-s$, because the
leading exponent $4-s$ of $b$ is odd. It follows that
$v_E(T_*)=(3-s)-(-s-1)=4$ and $v_E(\beta)=-s$.
Sending $T$ to $T_*$ therefore makes $E$ a totally ramified
extension of $F=k((T))$ of degree four. Moreover, the values
$4$ and $-s$ are coprime, so $F[\beta]$ has the full value
group of $E$ and hence equals $E$. This supplies the required
quartic type field and coefficient.
To recover the type, let $\frP$ consist of the
$F$-linear endomorphisms of $E$ carrying $\pp_E^i$ into $\pp_E^{i+1}$
for every $i\in\Z$. On $J=E^\times(1+\frP^j)$ set, for
$e\in E^\times$ and $Y\in\frP^j$,
\[
 \Lambda(e(1+Y))
  =\xi_{\rm odd}(e)\,\psi_F(\tr(\beta Y)).
\]
Here $\tr$ is the trace of an $F$-linear endomorphism
of $E$. Reversing the deep-unit calculation and using the
residue--trace identity shows that $\xi_{\mathrm{odd}}$ and
$1+Y\mapsto\psi_F(\tr(\beta Y))$ agree on
$E^\times\cap(1+\frP^j)$. The latter map is a character of
$1+\frP^j$: for $Y,Y'\in\frP^j$ the product error $\beta YY'$ lies
in $\frP^{2j-s}\subset\frP$, and its trace lies in $\pp_F$, on
which $\psi_F$ is trivial. It is invariant under conjugation by $E^\times$, which commutes
with $\beta$. Hence $\Lambda$ is a well-defined character of $J$.
Compact induction from $J$ to the $F$-linear automorphism group
$\GL_F(E)\simeq\GL_4(F)$ gives $\pi$.
Proposition~\ref{prop:odd-inverse-independence} shows that the
isomorphism class of $\pi$ is independent of $u$, $\Omega$ and
the representative of the inducing pair. Theorem~\ref{thm:odd-fourier-bijection} shows
that the constructions are inverse on isomorphism classes.

\emph{Comparison of factors.}
Theorem~\ref{rev-odd-scalar-comparison} compares the local factors
of $\pi\times\eta$ and $\Sigma\otimes\eta$ for characters $\eta$ of $F^\times$.
For an example of the quadratic comparison, take $s>4$ and
a scalar-twist minimal ramified quadratic supercuspidal
representation $\tau$ of $\GL_2(F)$ with odd Swan conductor $t>2$.
Let $D/F$ be its quadratic type field and $\gamma\in D$ a
coefficient with $v_D(\gamma)=-t$. Let $\vartheta$ be the
restriction of the corresponding extended type to $D^\times$.
Form the polynomials
\[
 P_\pi(Z)=N_{E/F}(Z+\beta),\qquad
 P_\tau(Z)=N_{D/F}(Z+\gamma).
\]
These algebraic norms are determinants of multiplication, so
they make sense even when $E/F$ or $D/F$ is inseparable.
The roots of $P_\pi$ and $P_\tau$ have $F$-valuations $-s/4$
and $-t/2$, respectively. These are distinct because $s$ is
odd, so $P_\tau(\beta)\in E^\times$ and
$P_\pi(\gamma)\in D^\times$. Thus the two field characters
in the following formula are evaluated on nonzero elements.
By Theorem~\ref{rev-odd-fourier-pair-result},
\[
 \eps(1/2,\Sigma\otimes\rec_{2,F}(\tau),\psi_F)
   =\xi_{\mathrm{odd}}(P_\tau(\beta))^{-1}
      \vartheta(P_\pi(\gamma))^{-1}.
\]
The Rankin--Selberg integral for $\pi\times\tau$ gives the same
expression for $\eps(1/2,\pi\times\tau,\psi_F)$
(Proposition~\ref{rev-odd-endpoints-result}).
Theorem~\ref{rev-odd-quadratic-comparison} compares the local factors
of $\pi\times\tau$ and $\Sigma\otimes\rec_{2,F}(\tau)$ for the
remaining quadratic tests and extends the comparison to scalar twists.

\subsubsection{\texorpdfstring{Two residues and a Frobenius sign for $s_{\min}=2$}{Two residues and a Frobenius sign for s min=2}}

At Swan conductor two, the arithmetic inverse of
$\mathcal F^{(0,\infty)}_\Psi$ sends the quartic parameter $\Sigma$
to a representation $R$ of $W_{k((b))}$ with rank two and break one.
Its leading ramification is scalar: removing an Artin--Schreier
character of break one leaves a rank-two representation of Swan
conductor one and break $1/2$. These two factors determine the
residues $b_2,d_2\in k^\times$ that specify the tame-twist orbit.
We first explain how the same residues occur in a quartic type.

\emph{Automorphic to Weil.}
Choose the totally ramified quartic type field $D=F[\beta]$
of Lemma~\ref{rev-even-compact-orbits} and put $X=T\beta$.
Here $v_D(X)=2$. Writing a bar for reduction to $k$, set
\[
 b_2=\overline{X^2/T},\qquad
 B_0=X^2/T-b_2,\qquad d_2=\overline{B_0^2/X}.
\]
Since $v_D(T)=4$ and $v_D(X)=2$, the element $X^2/T$ is a
unit, so $b_2\ne0$. By the lemma, $B_0$ is a uniformizer;
therefore $v_D(B_0^2/X)=0$ and $d_2\ne0$ as well.
Let $\pi^0_{b_2,d_2}$ be the compact induction to $\GL_4(F)$ of
the explicit extended type in Definition~\ref{def:swan-two-candidate}.
Lemmas~\ref{rev-even-named-digits} and~\ref{rev-even-compact-orbits} give
\[
 \pi\simeq\pi^0_{b_2,d_2}\otimes(\chi\circ\det)
\]
for a tame quasi-character $\chi$ of $F^\times$.

To see where the two residues enter the normalization of this
extended type, let $\alpha_2,\varkappa_2\in k$ satisfy
$\alpha_2^2=b_2$ and $\varkappa_2^2=d_2/\alpha_2$.
They are unique because squaring is an automorphism of $k$.
Use the model $F[w]$ with $w^4=T$. The type representation
$\Lambda_2$ acts on the space of functions $k\to\C$.
Its restriction to $k^\times$ is trivial, and the $F$-linear
automorphism given by multiplication by $w$ acts by the finite Fourier operator
\[
 (\Lambda_2(w)f)(y)=q^{-1/2}\sum_{x\in k}
                \Psi(\alpha_2xy+\varkappa_2y)f(x).
\]
This specifies the action at the uniformizer $w$ as part of the
extended type. With this normalization,
Lemma~\ref{lem:swan-two-type-normalization} shows that
$\pi^0_{b_2,d_2}$ is irreducible and supercuspidal.

The Weil construction uses the rank-two representations of $W_F$
\[
 \mathcal K_a=
   \unr_F(-q^{-1/2})\otimes
   \mathcal F^{(0,\infty)}_\Psi
        \bigl(\AS_{\Psi,k((b))}(a/b)\bigr)
                \qquad(a\in k^\times).
\]
The Artin--Schreier input has rank one and Swan conductor one,
so the Fourier rank formula gives rank two and break $1/2$;
the unramified factor fixes the Frobenius normalization.
Lemma~\ref{lem:rank-two-kloosterman-parameter} identifies
$\mathcal K_a$ with $\rec_{2,F}(\tau_a)$ for the Swan-one
supercuspidal $\tau_a$ of $\GL_2(F)$ in
Definition~\ref{def:quadratic-swan-one-type}. Thus the same
representations also supply the quadratic tests below.

Write $\Psi(x)=(-1)^{\Tr_{k/\mathbb F_2}(\alpha_\Psi x)}$,
where $\alpha_\Psi\in k^\times$ and $\Tr$ denotes
field trace. The tensor identity of
Lemma~\ref{rev-even-tensor-identity} gives the quartic parameter
in terms of the two distinct nonzero roots
$\upsilon_1,\upsilon_2\in\overline k$ of
\[
                   Z^2+b_2Z+\alpha_\Psi^2d_2^2=0.
\]
The roots are distinct and nonzero because the derivative $b_2$ and
the constant term do not vanish.
Frobenius either fixes both roots or exchanges them.
If both roots lie in $k$, put
$S_{b_2,d_2}=\mathcal K_{\upsilon_1}\otimes\mathcal K_{\upsilon_2}$.
Otherwise they are conjugate over the quadratic extension $k_2/k$.
Take $K=k_2((T))$, form $\kappa=\mathcal K_{\upsilon_1}$ over $K$
using $q^2$ and $\Psi\circ\Tr_{k_2/k}$, and let
$S_{b_2,d_2}$ be its tensor induction from $W_K$ to $W_F$.
This supplies a $W_F$-action on the tensor product of the two
conjugate rank-two factors. If $V_\kappa$ is the space of $\kappa$,
the restriction to $W_K$ acts on
$V_\kappa\otimes V_\kappa$ by
$h\mapsto\kappa(h)\otimes\kappa(\Phi_Fh\Phi_F^{-1})$
for $h\in W_K$. For $v,v'\in V_\kappa$, the action of $\Phi_F$
sends $v\otimes v'$ to $v'\otimes\kappa(\Phi_F^2)v$, which fixes
the convention for tensor induction.
The parameter is
\[
 \Sigma=\Sigma^0_{b_2,d_2}\otimes\chi,\qquad
 \Sigma^0_{b_2,d_2}
    =S_{b_2,d_2}\otimes\unr_F\bigl(\Psi(d_2/b_2)\bigr).
\]
The unramified factor preserves the restriction to wild inertia;
the minimizing quadratic test $\tau_{b_2}$ below fixes its value
at $\Phi_F$.

\emph{Weil to automorphic.}
Let $R$ be the arithmetic inverse transform of $\Sigma$ under
$\mathcal F^{(0,\infty)}_\Psi$. Over $B=k((b))$ it has rank
two and Swan conductor two. Denote by $\mathcal K_a^{(b)}$
the same rank-two construction as $\mathcal K_a$ with target
uniformizer $b$. Lemmas~\ref{rev-even-initial-inverse}
and~\ref{lem:quadratic-swan-one-tame-orbits} give
\[
 R\simeq\mu\otimes\AS_{\Psi,B}(b_2/b)
                       \otimes\mathcal K_{d_2}^{(b)}
\]
for a tame quasi-character $\mu$ of $W_B$.
Tensoring with $\AS_{\Psi,B}(-b_2/b)$ cancels
the break-one factor and leaves $\mu\otimes\mathcal K_{d_2}^{(b)}$
of break $1/2$. Any other coefficient leaves a nontrivial
break-one character, whose break cannot be cancelled by the
break-$1/2$ factor. This identifies $b_2$ uniquely. The rank-two
Swan-one classification then recovers $d_2$ from the tame-twist
orbit of the remaining representation.

To recover the tame twist over $F$, compare the two parameters
on wild inertia. Proposition~\ref{rev-even-tame-orbit} shows that
\[
 M=\Hom_{P_F}(\Sigma^0_{b_2,d_2},\Sigma),\qquad
 w\cdot f=\Sigma(w)f\Sigma^0_{b_2,d_2}(w)^{-1}
                           \quad(w\in W_F)
\]
is a line: the two restrictions to $P_F$ are isomorphic and
irreducible. Normality of $P_F$ in $W_F$ makes the displayed
action preserve this line, and $P_F$ acts trivially on it.
The resulting character is therefore tame. It is $\chi$,
including its value at $\Phi_F$, so the recovered automorphic
representation is
$\pi^0_{b_2,d_2}\otimes(\chi\circ\det)$.

\emph{Comparison of factors.}
For the residue comparisons, pair $(\pi^0_{b_2,d_2})^\vee$
with $\tau_a$ and $S_{b_2,d_2}^\vee$ with $\mathcal K_a$.
Dualizing gives $\pi^0_{b_2,d_2}\times\tau_a^\vee$ and
$S_{b_2,d_2}\otimes\mathcal K_a^\vee$, preserving the respective
Swan conductors. The automorphic test is therefore the test by
$\tau_a^\vee$ in \S\ref{subsec:intro-theorem}. These quadratic
tests detect the two residues separately.
Proposition~\ref{prop:swan-two-quadratic-conductors} gives
\[
 \Sw((\pi^0_{b_2,d_2})^\vee\times\tau_a)
  =\Sw(S_{b_2,d_2}^\vee\otimes\mathcal K_a)
  =\begin{cases}3,&a=b_2,\\4,&a\ne b_2.\end{cases}
\]
The unique minimum identifies $b_2$. For a tame character
$\nu$ of $F^\times$ with $\nu(T)=1$, replacing the minimizing
tests $\tau_{b_2}$ and $\mathcal K_{b_2}$ by
$\tau_{b_2}\otimes(\nu\circ\det)$ and $\mathcal K_{b_2}\otimes\nu$,
respectively, multiplies the central epsilon factors of both
pairs, with additive character $\psi_F$, by $\nu(b_2d_2^2)^{-1}$
(Propositions~\ref{rev-even-minimizing-tame}
and~\ref{rev-even-triple-kloosterman}). Such $\nu$ run through
all characters of $k^\times$, since they are trivial on $U_F^1$
and have $\nu(T)=1$. The multiplier values therefore determine
$b_2d_2^2$. Since $b_2$ is already known and squaring is bijective
on $k^\times$, they determine $d_2$.

For $a=b_2$, the central epsilon factor of
$(\pi^0_{b_2,d_2})^\vee\times\tau_{b_2}$ divided by that of
$S_{b_2,d_2}^\vee\otimes\mathcal K_{b_2}$, both taken with $\psi_F$,
is $\Psi(d_2/b_2)$ (Lemma~\ref{rev-even-named-kl-sign}).
The minimizing pair has Swan conductor three. Twisting
$S_{b_2,d_2}$ by an unramified sign multiplies the epsilon factor
of the dual pair by that same sign, because its exponent is $-3$.
Thus the computed ratio forces the correcting sign
$\Psi(d_2/b_2)$ in $\Sigma^0_{b_2,d_2}$.
For the logarithmic character $\psi_F$, replacing $\Sigma$ by
$\Sigma\otimes\unr_F(z)$, with $z\in\C^\times$, multiplies
$\eps(1/2,\Sigma,\psi_F)$ by $z^2$ and
$\eps(1/2,\Sigma^\vee\otimes\mathcal K_{b_2},\psi_F)$ by $z^{-3}$.
Since $z=(z^2)^2z^{-3}$, the standard factor and the minimizing pair
together recover the full unramified twist
(Corollary~\ref{cor:swan-two-minimizing-pair}).
Theorem~\ref{rev-even-swan-two-comparison} establishes the bijection
and all the rank-one and rank-two comparisons on these
scalar-twist orbits.

\subsubsection{\texorpdfstring{A rank-two representation and its scalar twist for $s_{\min}=2m>2$}{A rank-two representation and its scalar twist for s min=2m>2}}

Since $4\nmid s_{\min}$, here $m\ge3$ is odd. The inverse
Fourier transform is induced through a tame extension from a
rank-two representation $V$ of integral break $m$.
We twist $V$ by the inverse of a scalar character
$\lambda$ to obtain a scalar-twist minimal rank-two input for the
known correspondence. The two pieces have
different roles in reconstructing the quartic type. The scalar
character supplies the leading term of its coefficient and a
quadratic test. The rank-two input supplies the lower term and
the character on the quadratic type field.

\emph{Weil to automorphic.}
The break of $\Sigma$ is $m/2>1$. Put $B=k((x))$, $b=x^{-1}$
and form the normalized inverse transform, a representation of $W_B$:
\[
 R=\unr_B(q^{-1/2})\otimes
       \mathcal F^{(\infty,\infty)}_{T,x}(\Sigma).
\]
Here the kernel is $\AS_\Psi(1/(Tx))$, and the subscripts specify
source and target coordinates in that
order. Proposition~\ref{prop:even-fourier-inverse} shows that $R$
has rank $2(m-2)$ and Swan conductor $2m$. The proposition also
recovers a totally tamely ramified extension $E/B$ of degree
$m-2$ and a rank-two representation $V$ of $W_E$, irreducible
on wild inertia, with
\[
 R\simeq\Ind_{W_E}^{W_B}V,\qquad \Sw_E(V)=2m.
\]
The pair $(E,V)$, including the arithmetic action on $V$, is
unique up to $W_B$-conjugacy. Choose a character $\lambda$ of $W_E$
minimizing the Swan conductor of $V_0=V\otimes\lambda^{-1}$.
The same proposition gives
\[
 \Sw_E(\lambda)=m,\qquad
 r:=\Sw_E(V_0)\in\{1,3,\ldots,2m-1\}.
\]
Thus $V_0$ has break $r/2<m$: the twist has removed the scalar
part of break $m$. The number $r$ is the minimum over all scalar
twists, so it is intrinsic to $V$ even when $\lambda$ can vary.

Choose a uniformizer $u$ of $E$ with $b=b_0u^{-(m-2)}$ for
$b_0\in k^\times$. Use the character
$\psi_E(y)=\Psi(\Res_E(y\,du/u))$.
The known correspondence gives
$\pi_0=\rec_{2,E}^{-1}(V_0)$ on $\GL_2(E)$. Choose a totally
ramified quadratic type field $L/E$ for $\pi_0$, together with a
coefficient $\gamma\in L$ with $v_L(\gamma)=-r$ and a full character
$\xi_0$ of $L^\times$, as in Proposition~\ref{rev-even-quartic-field}.
Regard $\lambda$ as a character of $E^\times$ by local reciprocity
and choose a coefficient $C\in E$ satisfying
\[
 v_E(C)=-m,\qquad
 \lambda(1+y)=\Psi\bigl(\Res_E(Cy\,du/u)\bigr)
            \quad(y\in\pp_E^{(m+1)/2}).
\]
Combine the two coefficients by putting
\[
                    \beta=C+\gamma,\qquad T_*:=b/\beta.
\]
Since $v_L(C)=-2m<-r=v_L(\gamma)$, there is no cancellation
in $\beta=C+\gamma$, and $v_L(\beta)=-2m$.
Together with $v_L(b)=-2(m-2)$ this gives $v_L(T_*)=4$.
The residue field of $L$ is $k$, so
$[L:k((T_*))]=4$. Identifying $F$ with $k((T_*))$ by
$T\mapsto T_*$ makes $L/F$ totally ramified and quartic.
Proposition~\ref{rev-even-quartic-field} establishes the further
assertion $F[\beta]=L$, which makes $\beta$ a coefficient on
this quartic type field.

Define a character of $L^\times$ by
\[
 \zeta_L=\xi_0\,(\lambda\circ N_{L/E})
                        \AS_{\Psi,L}(\beta).
\]
The norm $N_{L/E}$ pulls $\lambda$ back to $L^\times$ and is
defined even if $L/E$ is inseparable.
Proposition~\ref{rev-even-simple-character} constructs the
quartic simple character with coefficient $\beta$ and
restriction $\zeta_L|_{U_L^1}$. We retain the full character
$\zeta_L$ for the uniformizer normalization below. The proof of
Lemma~\ref{rev-even-native-scalar} gives a type group $J\subset\GL_4(F)$
containing $L^\times$ through its multiplication action on $L$,
and compatible extensions $\Lambda$ to $J$.

\emph{Fixing the uniformizer action.}
Require the compact induction of $(J,\Lambda)$ to have central
character corresponding to $\det\Sigma$ under local reciprocity
and central standard epsilon factor $\eps(1/2,\Sigma,\psi_F)$.
Lemma~\ref{rev-even-standard-uniformizer} shows that the standard
functional equation makes $\Lambda(\beta)$ scalar and fixes its
value. The central character fixes $\Lambda(T)$ and the action
on $k^\times$, while $\zeta_L|_{U_L^1}$ fixes the principal units.
The valuations $v_L(\beta)=-2m$ and $v_L(T)=4$ generate
$2\Z$ because $m$ is odd. These data therefore determine
the scalar operators $\Lambda(z)$ for every $z\in L^\times$
of even valuation.
For a uniformizer $Y$ of $L$, the square $\Lambda(Y)^2$ is now fixed.
The two remaining compatible choices of $\Lambda(Y)$ differ
by sign; their compact inductions differ by twisting with
$\unr_F(-1)\circ\det$.
To distinguish them using the sign criterion of
\S\ref{subsec:intro-theorem}, we build a quadratic test from the
same $C$ and $\lambda$. Put
\[
 T_0=b/C,\qquad F_0=k((T_0)),\qquad
 \zeta_{\mathrm{al}}
      =\lambda^{-1}\AS_{\Psi,E}(C).
\]
Now $v_E(T_0)=2$, so $E/F_0$ is quadratic. The coefficient
$C\in E$ and character $\zeta_{\mathrm{al}}$ of $E^\times$
define a quadratic type over $F_0$. Compactly induce this type
to $\GL_2(F_0)$ and transport the resulting representation to
$\GL_2(F)$ through $F_0\simeq F$, $T_0\mapsto T$.
Call this \emph{aligned} test $\tau_{\mathrm{al}}$, and put
$\rho_{\mathrm{al}}=\rec_{2,F}(\tau_{\mathrm{al}})$.
Its inverse Fourier datum uses $\lambda^{-1}$ on the tame cover
$E/B$. Pairing this character with $V$ on $W_E$ gives
$V\otimes\lambda^{-1}=V_0$, of odd Swan conductor $r$. Lemma~\ref{rev-even-quadratic-fourier} gives
\[
                  \Sw(\Sigma\otimes\rho_{\mathrm{al}})=2m+r.
\]

Propositions~\ref{rev-even-aligned-period}
and~\ref{rev-even-aligned-sign} give the same Swan conductor
$2m+r$ for each automorphic candidate and compute the two
central epsilon factors. Since $2m+r$ is odd, changing the sign
of $\Lambda(Y)$ reverses the factor of
$\pi\times\tau_{\mathrm{al}}$. The computed constants identify a candidate
matching the factor of $\Sigma\otimes\rho_{\mathrm{al}}$; the
sign reversal makes that candidate unique.
Let $\delta_{m-2}$ be the sign of the permutation of the
$(m-2)$-th roots of unity in $\overline k$ induced by geometric
Frobenius. This permutation records the tame conjugates in the
Fourier calculation; together with the Fourier normalization
it gives the correcting sign $-\delta_{m-2}$. Put
\[
                   \xi_L=\zeta_L\,\unr_L(-\delta_{m-2}).
\]
For $z\in L^\times$ of even valuation,
$\Lambda(z)=\xi_L(z)\id$. At a uniformizer $Y$ of $L$, the operator
$\Lambda(Y)$ is generally nonscalar. Choose, in the representation
space of $\Lambda$, the unit vector $v$ used for the aligned-test
period in Proposition~\ref{rev-even-aligned-period}, with the
Hermitian form linear in its first variable. The normalization is
\[
 \xi_L(Y)=\sqrt q\,\langle\Lambda(Y)v,v\rangle,
       \qquad \Lambda(Y)^2=\xi_L(Y)^2\id.
\]
The factor $\sqrt q$ comes from the overlap $q^{-1/2}$ of the
two unit weight vectors in the period model. The normalized
matrix coefficient $\sqrt q\,\langle\Lambda(Y)v,v\rangle$
is a square root of the scalar by which $\Lambda(Y)^2$ acts, and changes sign when $\Lambda(Y)$ does.
Thus it records the required extension value $\xi_L(Y)$ even
though $\Lambda(Y)$ itself is generally nonscalar.
Compact induction of $\Lambda$
from $J$ to $\GL_4(F)$ gives $\pi$.
Section~\ref{subsec:local-inputs} explains the role of $\Lambda(Y)$
in the Rankin--Selberg integral for $\pi\times\tau_{\mathrm{al}}$.

\emph{Automorphic to Weil.}
Starting with an extended type $(J,\Lambda)$ for $\pi$, take its
quartic field $L=F[\beta]$, set $b=T\beta$ and put $B=k((b^{-1}))$.
Since $v_L(b)=-2(m-2)$ and $m-2$ is odd, the principal-unit
part of $b$ has a unique $(m-2)$-th root. Absorbing it into $u$
gives $b=b_0u^{-(m-2)}$ with $b_0\in k^\times$ and $v_L(u)=2$.
Then $b^{-1}=b_0^{-1}u^{m-2}$ shows that $E=k((u))$ is
totally tamely ramified of degree $m-2$ over $B$.
The equality $v_L(u)=2$, with unchanged residue field $k$,
gives $[L:E]=2$.

Proposition~\ref{rev-even-recover-input} recovers a coefficient
$C\in E$ approximating $\beta$ so that $\gamma=\beta-C$ has
negative odd valuation $v_L(\gamma)$ and generates $L/E$.
The recursion defining the quartic simple character gives
$\lambda|_{U_E^1}$. If $\theta:U_L^1\to\C^\times$ is the
character satisfying $\Lambda(z)=\theta(z)\id$
for $z\in U_L^1$, then $\xi_0|_{U_L^1}$ is recovered by
\[
 \xi_0|_{U_L^1}
   =\theta\,
     \bigl((\lambda\circ N_{L/E})^{-1}
               \AS_{\Psi,L}(-\beta)\bigr)|_{U_L^1}.
\]
The action of $\Lambda$ on $k^\times$ and the value
$\sqrt q\,\langle\Lambda(Y)v,v\rangle$ at a uniformizer $Y$
give the remaining values of $\xi_L$. These determine the
full character because $L^\times=Y^{\Z}k^\times U_L^1$.
Undoing its unramified normalization recovers $\zeta_L$.
After extending $\lambda$ from $U_E^1$ to $E^\times$,
replace $\theta$ by $\zeta_L$ in the displayed recovery formula
and omit the restriction to $U_L^1$ to define $\xi_0$ on $L^\times$.
The quadratic type with field $L/E$, coefficient $\gamma$ and
character $\xi_0$ compactly induces to $\pi_0$ on $\GL_2(E)$.
Changing the extension of $\lambda$ by a tame character $\nu$
changes $\xi_0$ by $(\nu\circ N_{L/E})^{-1}$ and therefore twists
$\pi_0$ by $\nu^{-1}\circ\det_E$. The two changes cancel in
\[
                    V=\rec_{2,E}(\pi_0)\otimes\lambda.
\]
The resulting pair $(E/B,V)$, with the full $W_E$-action on $V$
including $V(\Phi_E)$, is independent, up to $W_B$-conjugacy,
of the scalar decomposition and the type-field realization
(Proposition~\ref{rev-even-choice-independence}).

The induction of $V$ to $W_B$ has rank $2(m-2)$ and Swan
conductor $2m$, hence break $m/(m-2)>1$. It therefore lies in
the domain of $\mathcal F^{(\infty,\infty)}$, whose output has
rank $2m-2(m-2)=4$ and Swan conductor $2m$.
With $x=b^{-1}$ we obtain
\[
 \Sigma=\unr_F(q^{-1/2})\otimes
    \mathcal F^{(\infty,\infty)}_{x,T}
        \bigl(\Ind_{W_E}^{W_B}V\bigr).
\]
Proposition~\ref{prop:even-fourier-inverse} shows that this
normalized transform inverts the normalized map $\Sigma\mapsto R$
at the start of this construction, including the operator $\Sigma(\Phi_F)$.
Lemma~\ref{rev-even-all-tests} compares the local factors of
$\pi\times\tau$ with those of the tensor product of $\Sigma$ and the
parameter of $\tau$, for the tests $\tau$ of ranks one and two of
\S\ref{subsec:intro-theorem}. Theorem~\ref{rev-even-higher-comparison}
establishes the resulting bijection on scalar-twist orbits.

\subsubsection{Restoring scalar twists}

The three constructions start from scalar-twist minimal inputs.
In the odd case, two minimal representations $\pi$ and
$\pi\otimes(\chi\circ\det)$ have the same Swan conductor $s_{\min}$.
Then $4\Sw(\chi)<s_{\min}$: equality is excluded by oddness, and
the opposite inequality would increase the Swan conductor of the twist.
By Proposition~\ref{rev-odd-covariance-result}, for such
a quasi-character $\chi$, twisting $\pi$ by $\chi\circ\det$ twists
its constructed parameter $\Sigma$ by $\chi$. In the two even cases the corresponding
compatibilities are part of Theorems~\ref{rev-even-swan-two-comparison}
and~\ref{rev-even-higher-comparison}. Accordingly, if
$\pi^{\min}=\pi\otimes(\eta\circ\det)$ is minimal and has
constructed partner $\Sigma^{\min}$, we assign
$\Sigma=\Sigma^{\min}\otimes\eta^{-1}$ to $\pi$.
Two choices of $\eta$ give minimal representatives related
by a scalar twist, and the stated compatibilities make the resulting
$\Sigma$ independent of that choice.

\subsection{The mixed-characteristic construction and minimizing quadratic tests}\runningguide{Introduction\quad\S\thesubsection\qquad The mixed-characteristic construction and minimizing quadratic tests}
\label{sec:intromixed}

In this subsection $F$ is a finite extension of $\mathbf Q_2$. We describe
the information on the automorphic side which replaces the inverse
Fourier transform. The unramified cases again have a common
description on the two sides. When inertia acts irreducibly, the
choice of an ordinary coefficient of the type enters the
construction, and one must determine how a change of coefficient
affects the field character.

\subsubsection{Unramified induction}

For $d=4$ or $2$ the orbit map is still that of
Proposition~\ref{prop:unramified-candidate-bijection}; its definition
does not require a comparison of the local factors. To prove that
comparison, we separate the integral and half-integral minima.
At an integral minimum the leading residue can have degree four
or two over $k$. In the latter case removal of the leading character
leaves a rank-two problem over the unramified quadratic extension,
and if the test and the residual type have the same leading orbit,
we use the lower-rank functional equation before averaging over the
units. At a half-integral minimum the residue of the normalized
square, which is $X^2/T$ in the notation of
\S\ref{subsec:intro-d2-reconstruction}, distinguishes the two cases
and determines a quadratic approximation. The quadratic tests
closest to that approximation then enter the recovery of the
inducing orbit. Chapters~\ref{ch:tame} and~\ref{ch:half}
give the comparisons and prove Theorem~\ref{thm:mixunr}.

\subsubsection{Odd minimum and change of presentation}

Suppose that $d=1$. Let
$\mathfrak A$ be the order of the period-four chain, and write
$\frP$ for its radical. At odd level $s$ a minimal
coefficient $\beta$ generates a totally ramified quartic extension
$D/F$, and the type is a character of
\[
             D^\times(1+\frP^{(s+1)/2})
\]
which, on the second factor, is the ordinary trace character of
$\beta$. To use the restriction to $D^\times$ as an inducing
character we would first have to recover $D$ from the type, and
there is already an ambiguity at this stage: the trace character
determines a coset of coefficients, and that coset need not
determine a field up to isomorphism. An \emph{ordinary
presentation} of the type consists of the chain, a coefficient in
this coset generating a field, and the character of that field;
the invariant object is the class of the presentation. In
Chapters~\ref{ch:odd-start}--\ref{ch:critical} we compare presentations by the companion basis,
correct their unit characters, and descend the correspondence from an odd
tame extension. The congruence for a changed coefficient and the
identity of the resulting characters hold to different precisions.

The scalar integrals of Lemma~\ref{lem:two-scalar-integrals} provide
a way of comparing two presentations. A change in the ordinary
coefficient changes the norm polynomial in those integrals. The
character correction must compensate for this change on the units,
and the value on a uniformizer must also be retained. To establish
the quadratic comparisons we keep track of the relative breaks,
which separate three cases. Strict and equal increments in the
quadratic approximation lead to different formulas for the change
of coefficient (Chapter~\ref{ch:increments}). At the critical
projective break $s/5$ (Chapter~\ref{ch:critical}) one first
constructs the inverse with a plane of leading differences fixed
and then proves that the choice of plane does not affect it.

Theorem~\ref{thm:modd} states the resulting correspondence at odd
minimum. Proposition~\ref{calcs:D6.1} gives the descent of the
gamma-factor identities and independence of the tame tower.
The proof in \S\ref{finish:thm:modd} combines this descent with the
constructions and inverses for the three cases. We shall need the
odd correspondence also over extensions of $F$.

\subsubsection{Even minimum and the common set of tests}

Keep the period-four chain and write $D=F[\beta]$ for the
type field of a minimal coefficient $\beta$.
At even level $2m$ with $m$ odd the valuations of
$1,\beta,\beta^2,\beta^3$ repeat modulo four. Put
$X=T^{(m+1)/2}\beta$, so that $v_D(X)=2$, and choose a monic
quadratic polynomial $f$ for which $v_D(f(X))$ is largest. Write
\[
          \delta=v_D\bigl(f(X)/T\bigr),\qquad u=2m-\delta .
\]
Since $\delta$ is odd, the valuations $0,2,\delta,2+\delta$ of
$1$, $X$, $f(X)/T$ and $Xf(X)/T$ lie in four distinct classes
modulo four. The same computation also measures the
failure of multiplication by $X$ to be a quadratic companion
operator: the critical exponent $k_0(\beta,\mathfrak A)$ of
\cite{BK} is $-u$. The conductor of the best
quadratic test, in Swan normalization, is $2m+u$. These are two
ways of computing the same integer $u$.

To see what is gained, let $\Sigma$ have irreducible restriction to
inertia and minimum Swan conductor $2m$ with $m>1$. Write
$S(A,B)=\Sw(A\otimes B^\vee)$ on the Weil side, with the
corresponding pair conductor on the automorphic side. Fix a
minimizing quadratic test, with Weil parameter $\rho_{\min}$, and
write the minimum as $S(\Sigma,\rho_{\min})=2m+u$. By
Lemma~\ref{lem:ball}, $u$ is odd and every irreducible quadratic
$\rho$ satisfies
\[
 S(\Sigma,\rho)=\max\{2m+u,\,2S(\rho_{\min},\rho)\};
\]
on the automorphic side the same identity holds for $\pi$, with the
integer $u$ computed above from the type. Hence a second test gives
the same minimum precisely when it lies in the ball
\[
                       S(\rho_{\min},\rho)\le m+(u-1)/2,
\]
and beyond this bound $S(\Sigma,\rho)=2S(\rho_{\min},\rho)$ is even.
This criterion involves only quadratic pairs. Thus the conductor
function determines the set of minimizing tests on either side, and
after matching a representation with a parameter, the full
set of choices can be read from either of them. If two parameters
give the same representation, we can compare their inverses using
the \emph{same} $\rho_{\min}$. This use of the conductor function is
different from the use of the local converse theorem, which
identifies two representations with the same factors. For two
choices within the set of minimizers the individual epsilon factors
still have to be compared. In the inverse construction we may first
choose one common test, identify the automorphic representations by
their individual factors and then use the inverse at that test
(\S\ref{sec:assembly}).

For example, suppose $\rho_{\min}$ is induced from a character of a ramified
quadratic field $P$ of least possible break $i$. Write $n=m-2i$.
Over $P$ one removes that character. The two alternatives are
$u<2n$ and $u>2n$; equality is excluded by parity. In the first
case a low-break summand is separated from its conjugate. In the
second one recovers an odd quartic problem over $P$. This is why the
odd case is needed over extensions of the original field.
If $\rho_{\min}$ is primitive, that is, not induced from a character, the
corresponding boundary is $2m/3$,
as one sees after a tame cubic step. The full field character and
its conjugate have to be distinguished in passing back to $F$.
Sections~\ref{sec:marks}--\ref{sec:medge} give this construction,
including the two smallest values $m=3,1$.

\subsubsection{The inverse and the individual signs}

Fix an ordinary presentation $\mathfrak a$ of the rank-two type of
the minimizing test, defined as in the quartic case. At this
presentation we have
two maps, one in each direction. For $m\ge5$,
Proposition~\ref{prop:fixedmark} asserts that their composites are
the identity. This assertion concerns a prescribed presentation.
To pass from it to an inverse on isomorphism classes, suppose that
two parameters give the same supercuspidal representation. The
comparison of local factors gives the same pair-conductor function,
so Lemma~\ref{lem:loc-marks} allows us to use a common $\rho_{\min}$ and
the same presentation $\mathfrak a$ for both parameters. The inverse
at that presentation then identifies the two parameters.

It is therefore essential to compare the factors for tests other
than the one used to construct the inverse. Theorem~\ref{thm:signs}
does this for $m\ge5$. The two small values of $m$ require a
separate argument. For $m=3$ one uses the split comparison or
passes to an odd tame tower on which the minimum is large enough.
For $m=1$ the Swan-two types give a direct description.
Theorem~\ref{thm:medge} gives both small cases.

There are two different sign questions here. If a quotient of
epsilon factors becomes one after a tame extension of odd degree,
its possible order can be bounded using the two fields of values.
At a change of conductor, two identities obtained by squaring a
comparison still leave its sign undetermined. For that calculation
we use two minimizing polynomials. In suitable residual coordinates
they differ by $TB$, and the relation on their common support is
$y(y-B)=A$. Fourier inversion on the unit quotient gives a product
of the two summands at each $y$. This product determines the comparison,
including its sign.

Table~\ref{tab:mixed-proof} locates each principal assertion of the
mixed-characteristic construction and the conclusion of its proof.

\begin{table}[htbp]
\centering\small
\setlength{\tabcolsep}{4pt}
\renewcommand{\arraystretch}{1.2}
\begin{tabular}{@{}>{\raggedright\arraybackslash}p{.262\linewidth}
                    >{\raggedright\arraybackslash}p{.432\linewidth}
                    >{\raggedright\arraybackslash}p{.223\linewidth}@{}}
\hline
Statement & Main steps & Conclusion of proof\\
\hline
Theorem~\ref{thm:mixunr} & Unramified induction at integral and half-integral minima
(Chapters~\ref{ch:tame}--\ref{ch:half}) & \S\ref{finish:thm:mixunr}\\[3pt]
Theorem~\ref{thm:modd} & Ordinary characters, quadratic comparisons and descent at odd minimum
(Chapters~\ref{ch:odd-start}--\ref{ch:critical}) & \S\ref{finish:thm:modd}\\[3pt]
Proposition~\ref{prop:fixedmark} & The common minimum, split and irreducible restriction, and primitive descent
(Chapters~\ref{ch:marks}--\ref{ch:nonsplit}) & \S\ref{finish:prop:fixedmark}\\[3pt]
Theorem~\ref{thm:signs} & Variation of the minimizing polynomial and recovery of the individual signs
(\S\S\ref{sec:msigns}--\ref{app:F4}) & \S\ref{finish:thm:signs}\\[3pt]
Theorem~\ref{thm:medge} & The cases $m=3$ and $m=1$ (\S\ref{sec:medge}) & \S\ref{finish:thm:medge}\\
\hline
\end{tabular}
\par\smallskip
\caption{The mixed-characteristic construction in residue characteristic two.}
\label{tab:mixed-proof}
\end{table}

\subsection{Quadratic tests in construction and comparison}\runningguide{Introduction\quad\S\thesubsection\qquad Quadratic tests in construction and comparison}
\label{subsec:local-inputs}
In this subsection $F=k((T))$ has characteristic two, and the
calculations illustrate the constructions of
\S\S\ref{subsec:intro-unramified}--\ref{subsec:intro-fourier}.
In mixed characteristic the corresponding case
division is given in \S\S\ref{sec:munr}--\ref{sec:medge}.

Fix a constructed pair $(\pi,\Sigma)$ and a quadratic test $\tau$,
and put $\rho=\rec_{2,F}(\tau)$. Since the supercuspidal ranks are
unequal, the Euler factors and their duals are one
(Lemma~\ref{rev-unequal-ranks}). The remaining comparison is therefore
that of epsilon factors. Once the conductor of $\pi\times\tau$
agrees with that of $\Sigma\otimes\rho$ and
$\det\Sigma=\omega_\pi$, Lemma~\ref{rev-all-normalizations}
reduces it to
\[
 \eps(1/2,\pi\times\tau,\psi_F)
   =\eps(1/2,\Sigma\otimes\rho,\psi_F)
\]
for the character $\psi_F$ of \S\ref{subsec:intro-fourier}.
The conductor determines the dependence of these epsilon factors on
the complex variable $s$. The determinant
of $\Sigma\otimes\rho$ is $\omega_\pi^2\omega_\tau^4$, which gives
the same change of additive character as on the automorphic side.
Every nontrivial additive character is $x\mapsto\psi_F(cx)$ for
some $c\in F^\times$, so this also gives the comparison for every
choice of additive character.

The main difficulty occurs when the test cancels the most ramified
part of a character in the quartic type. The Weil tensor product
then tells us which lower-rank factors to expect. On the automorphic
side we have to find the representations giving those factors
inside a quartic integral. In the higher even construction we also
use cancellation deliberately to select the sign of a uniformizer
operator.

\subsubsection{What the Rankin--Selberg integral measures}

The functional equation compares a nonzero integral of Whittaker
functions for $\pi$ and $\tau$ with the corresponding integral for
$\pi^\vee$ and $\tau^\vee$. To see how the
choice of functions helps, consider the extended type $(J,\Lambda)$ of
$\pi$. Its lattice chain $(L_i)_{i\in\Z}$ in $F^4$ satisfies
$L_{i+1}\subsetneq L_i$ and $L_{i+e}=T L_i$ for some $e\ge1$.
Put
\[
 \frP^j=\{Y\in\End_F(F^4)\mid
                    YL_i\subset L_{i+j}\text{ for all }i\}.
\]
On a suitable subgroup $H=1+\frP^j\subset J$, with $j\ge1$,
the action takes the form
\[
 \Lambda(1+Y)=\psi_F(\tr(\beta Y))\id
       \qquad(Y\in\frP^j).
\]
Thus $\beta$ is an ordinary coefficient in the sense of
\S\ref{subsec:intro-d2-reconstruction}. We say that two
coefficients agree on $H$ if they give the same character there.

The Whittaker functions constructed from the types allow us to
integrate first over finite congruence quotients. On each such
quotient where the types of $\pi$ and $\tau$ act by characters, orthogonality
eliminates every term for which the product of those characters is
nontrivial.
When the characters cancel, the surviving terms can involve
matrix coefficients $\ell(\Lambda(g)v)$ with $g\in J$ outside $H$,
where $v$ lies in the space of $\Lambda$ and $\ell$ in its dual.
Thus the scalar characters determine which congruence terms
survive, while evaluating those terms also requires the action of
$\Lambda$ outside $H$, including field units and uniformizers.
Lemma~\ref{lem:integral-unramified-companion-vector} constructs the
vectors for $d=4$, and Propositions~\ref{rev-period-prop-11}
and~\ref{rev-period-prop-13} do so in the cases of $d=2$ below.

\subsubsection{\texorpdfstring{For $d=4$, cancellation reveals a quadratic representation}{For d=4, cancellation reveals a quadratic representation}}
\label{subsec:intro-quadratic-difficulties}

Let $K=F_2\subset L=F_4$, and let $\sigma$ generate
$\Gal(K/F)$. Test $\pi_\Gamma$ of
\S\ref{subsec:intro-unramified} against the representation
$\tau_\eta$ with parameter $\rho=\Ind_{W_K}^{W_F}\eta$,
where $\eta$ is a character of $K^\times$ with $\eta^\sigma\ne\eta$.
The restriction of $\rho$ to $W_K$ is $\eta\oplus\eta^\sigma$;
restriction to $W_L$ pulls these characters back by $N_{L/K}$.
Put
\[
 \chi_1=\Gamma(\eta\circ N_{L/K}),\quad
 \chi_2=\Gamma(\eta^\sigma\circ N_{L/K}).
\]
The projection formula then gives
\[
 \Sigma_\Gamma\otimes\rho\simeq
       \Ind_{W_L}^{W_F}\chi_1\oplus\Ind_{W_L}^{W_F}\chi_2.
\]

To see how one summand can acquire a smaller break, consider
the following case of Theorem~\ref{rev-unr-exhaustion}. Write
\[
 \Gamma=\lambda(\xi\circ N_{L/K}),\qquad
 \eta=\xi^{-1}\zeta.
\]
Here $\xi,\zeta$ are characters of $K^\times$ and $\lambda$ is
a character of $L^\times$. Their Swan conductors satisfy
\[
 m=\Sw_K(\xi)>\max\{h_0,h\},
 \qquad h_0=\Sw_L(\lambda),\qquad h=\Sw_K(\zeta).
\]
The restriction of $\xi$ to $U_K^m/U_K^{m+1}$ has two distinct
conjugates over $F$. The same holds for $\lambda$ over $K$ on
$U_L^{h_0}/U_L^{h_0+1}$, using the residue-field units when
$h_0=0$. Thus $\xi^{-1}$ cancels $\xi$ in the first summand,
whereas $\xi/\xi^\sigma$ in the second still has Swan conductor
$m$. The norm for $L/K$ induces the surjective residue-field
trace on each positive unit quotient, so we obtain
\[
 \chi_1=\lambda(\zeta\circ N_{L/K}),\qquad
 \Sw_L(\chi_1)=\max\{h_0,h\},\qquad \Sw_L(\chi_2)=m.
\]
Even at $h=h_0$, the norm pullback is invariant under
$\Gal(L/K)$, so it cannot cancel the noninvariant
restriction of $\lambda$ (Lemma~\ref{lem:absorb-quadratic-test}).

The epsilon factor attached to $\Ind_{W_L}^{W_F}\chi_1$ has a useful
interpretation over $K$. Put
\[
 \Pi_\lambda=\rec_{2,K}^{-1}
       \left(\Ind_{W_L}^{W_K}\lambda\right),\qquad
 \psi_K=\psi_F\circ\Tr_{K/F}.
\]
The noninvariance of $\lambda$ under $\Gal(L/K)$
makes the induced rank-two parameter irreducible, so $\Pi_\lambda$
is supercuspidal. Write $\eps_H$ for an epsilon factor over a field
$H$ and $\Pi\otimes\zeta$ for the twist by $\zeta\circ\det_K$ on
$\GL_2(K)$. Induction in stages and twist compatibility of the
correspondence for $\GL_2$ give
\[
 \eps_F\!\left(s,\Ind_{W_L}^{W_F}\chi_1,\psi_F\right)
       =\eps_K(s,\Pi_\lambda\otimes\zeta,\psi_K).
\]
The $W_K$-representation being induced has dimension two.
The induction constant for $K/F$ is a sign because $K/F$ is
unramified quadratic, so its square is one.

For example, suppose $m/2<h_0<h<m$ and $2h<m+h_0$.
After the contribution of $\chi_2$ is extracted, the quartic
integral still contains a Whittaker integral for $\Pi_\lambda$
twisted by $\zeta$. Theorem~\ref{thm:strict-short-comparison}
applies the $\GL_2(K)\times\GL_1(K)$ functional equation to it,
recovering the displayed factor. For $m/2<h_0<h<m$ and $2h\ge m+h_0$,
Corollary~\ref{cor:midpoint-local-comparison}
evaluates a finite sum directly. When $h\le h_0$,
Lemma~\ref{lem:absorb-quadratic-test} incorporates the twist into
the inducing character, giving $\Pi_\lambda\otimes\zeta$ the
parameter $\Ind_{W_L}^{W_K}\chi_1$.
Theorem~\ref{rev-unr-exhaustion} assembles all conductor ranges
and includes the ramified tests by the scalar-twist reduction
of \S\ref{subsec:intro-unramified}.

\subsubsection{Why the finite sums need the full character}

A rank-one example illustrates the information required even after
the integral has been reduced to a finite sum. Let $\chi$ be a
character of $F^\times$ of Swan conductor $2h$ with $h\ge1$
an integer. With $\Psi$ as in \S\ref{subsec:intro-fourier}, write
\[
 \chi(1+T^{2h}z)=\Psi(cz)\quad(z\in k),\qquad
 R_\chi(x)=\chi(1+T^h x)\quad(x\in k),
\]
where $c\in k^\times$. Multiplying the units at depth $h$ gives
\[
 R_\chi(x)R_\chi(y)=R_\chi(x+y)\Psi(cxy).
\]
Thus $R_\chi$ is a quadratic refinement of the pairing
$(x,y)\mapsto\Psi(cxy)$. Multiplication by $x\mapsto\Psi(ax)$
for $a\in k$ preserves this relation and can change the sum
of the values of $R_\chi$.

Over $K=F_2$, the norm identity gives
\[
 R_{\chi,\rm Nm}(x):=(\chi\circ N_{K/F})(1+T^h x)
   =R_\chi(\Tr_{k_2/k}x)\Psi(cN_{k_2/k}x)
       \qquad(x\in k_2).
\]
By Proposition~\ref{prop:middle-norm-gauss},
\[
 q^{-1}\sum_{x\in k_2}R_{\chi,\rm Nm}(x)
     =-\left(q^{-1/2}\sum_{x\in k}R_\chi(x)\right)^2.
\]
For $k=\mathbb F_2$ and $c=1$, the two choices $R_\chi(1)=i$
and $R_\chi(1)=-i$ give the same pairing and yield $-i$ and $i$,
respectively, on the left. The leading coefficient $c$ therefore
does not determine the phase of the sum: the shallower values
$R_\chi(x)$ are also needed. This is why
Proposition~\ref{prop:strict-gap-galois-phase} identifies the
quadratic refinement in the quartic integral before applying the
norm formula to compare with the Weil factor.

\subsubsection{\texorpdfstring{For $d=2$, two rank-two representations over different fields}{For d=2, two rank-two representations over different fields}}

Keep $K=F_2$. Now the inducing representation itself is a
supercuspidal $\Pi$ of $\GL_2(K)$, with
\[
 \pi=\operatorname{ind}^{\mathrm{alg}}_{K/F}\Pi,\qquad
 \Sigma_2=\rec_{2,K}(\Pi),\qquad
 \Sigma=\Ind_{W_K}^{W_F}\Sigma_2.
\]
The projection formula gives
$\Sigma\otimes\rho\simeq\Ind_{W_K}^{W_F}(\Sigma_2\otimes\rho|_{W_K})$.
The parameter over $K$ has dimension four, so the unramified
quadratic induction constant occurs to the fourth power and is one.
If $\rho=\Ind_{W_K}^{W_F}\eta$, its restriction splits as
$\eta\oplus\eta^\sigma$. If $\rho|_{I_F}$ is irreducible, then
so is $\rho|_{W_K}$, since $I_K=I_F$; in this case put
$\tau_K=\rec_{2,K}^{-1}(\rho|_{W_K})$.
Multiplicativity in the first case and
the quadratic-pair comparison of
Corollary~\ref{cor:local-quadratic-pairs} in the second give
(Lemma~\ref{rev-period-arithmetic})
\[
 \eps_F(s,\Sigma\otimes\rho,\psi_F)=
 \begin{cases}
 \eps_K(s,\Pi\otimes\eta,\psi_K)
 \eps_K(s,\Pi\otimes\eta^\sigma,\psi_K),
       &\rho=\Ind_{W_K}^{W_F}\eta,\\[2pt]
 \eps_K(s,\Pi\times\tau_K,\psi_K),
       &\rho|_{I_F}\text{ is irreducible}.
 \end{cases}
\]
The difficulty in the second case is that cancellation in the integral
can produce a second rank-two representation over a \emph{ramified}
quadratic field $E/F$. We explain how this representation over $E$
arises and how its Whittaker integral enters the comparison with
$\eps_K(s,\Pi\times\tau_K,\psi_K)$.

Assume that the break of $\Pi$ is minimal under scalar twists from
$F$, with $\Sw(\Pi)=2a-1$ for an integer $a\ge1$, in the situation of
Lemma~\ref{rev-period-approx} and Proposition~\ref{rev-period-prop-13}.
On $V=K^2$ the ordinary coefficient is $\beta=T^{-a}X$, where
$X$ is a uniformizer of a ramified quadratic field $D=K[X]$.
Write the minimal polynomial of $X$ over $K$ as
\[
 Z^2+p_X Z+n_X,\qquad p_X\in T\OO_K,\quad v_K(n_X)=1,
 \qquad \overline{n_X/T}\in k^\times.
\]
The last condition puts the leading residue in $k$ and allows
an approximation of $X$ by a matrix $x$ over $F$. Identify $V$
with the $K$-space $D$ and use its basis $(1,X)$. Truncate each
of $p_X,n_X$ just before its first coefficient outside $k$,
leaving elements of $F$ unchanged. Substituting these coefficients
in the matrix of multiplication by $X$ gives $x$. Since
$\overline{n_X/T}\in k^\times$, the term of degree one in the
constant coefficient survives this truncation, so the resulting
polynomial is still Eisenstein and
$E=F[x]$ is ramified quadratic, possibly inseparable.
Since $V$ has dimension two over $E$, the centralizer of $x$
in $\GL_4(F)$ is the $E$-linear automorphism group
$\operatorname{Aut}_E(V)\simeq\GL_2(E)$.
The composite $D_*=KE$ is unramified quadratic over $E$.

Suppose $T^{-a}x$ and $\beta$, viewed in $\End_F(V)$, give the
same scalar character on $H=1+\frP^a\subset\GL_4(F)$,
where $\frP$ is the ideal of the quartic lattice chain
defined above. Proposition~\ref{rev-period-prop-21}
then presents the extended type of $\Pi$ so that its restriction to
$D_*^\times$ is a character $\lambda_*$. This restriction gives
the values on units and a uniformizer directly, even when $D$
and $D_*$ are different subfields of $\End_K(V)$.
To isolate the part of the action that remains after cancellation,
Proposition~\ref{rev-period-prop-13} removes a scalar determinant
twist over $E$. For $t\in D_*^\times\subset\GL_2(E)$ one has
$\det_E(t)=N_{D_*/E}(t)$, so removing that twist divides
$\lambda_*$ by a norm pullback. Let $\chi_E$ extend the character
prescribed by $T^{-a}x$ on $U_E^a$ to $E^\times$, with the
extension chosen so that
\[
 \rho_{\rm res}=\lambda_*/(\chi_E\circ N_{D_*/E})
\]
has minimum Swan conductor under further norm twists.
In the positive case $0<u=\Sw_{D_*}(\rho_{\rm res})<a$,
the two conjugates of $\rho_{\rm res}$ over $E$ are distinct.
The residual representation over $E$ is
\[
 R_E=\rec_{2,E}^{-1}\!\left(
       \Ind_{W_{D_*}}^{W_E}
       (\rho_{\rm res}\,\unr_{D_*}(-1))\right),
 \qquad \Sw(R_E)=2u
\]
in the normalization of Definition~\ref{def:rev-period-derived-swan}.

For a quadratic test $\tau$ admitting the matrix $T^{-a}x\in M_2(F)$
as an ordinary coefficient, let $\vartheta_\tau$ be its type character on $E^\times$. The key step of
Proposition~\ref{rev-period-prop-21} is to identify the restriction of the chosen
Whittaker function of $\pi$ to $\operatorname{Aut}_E(V)$ with
\[
              g\longmapsto\chi_E(\det_E g)W_{R_E}(g)
\]
for a Whittaker function $W_{R_E}$ of $R_E$. Substituting this
restriction in the surviving integral, together with the test
character $\vartheta_\tau$ on $E^\times$, gives the
$\GL_2(E)\times\GL_1(E)$ functional equation with $R_E$ twisted
by $\chi_E\vartheta_\tau$. On its Weil parameter this twist pulls
back by $N_{D_*/E}$. The pullback of $\chi_E$ cancels the
denominator in $\rho_{\rm res}$ and restores $\lambda_*$.
The inducing character on $D_*^\times$ becomes
\[
 \lambda_*\,\unr_{D_*}(-1)\,(\vartheta_\tau\circ N_{D_*/E}).
\]
The induction formula for $W_{D_*}\subset W_E$ expresses this
rank-two epsilon factor as the rank-one factor of the displayed
character over $D_*$ times the induction constant.
The proposition combines these factors with the evaluations of
$\lambda_*$ and $\vartheta_\tau$ and the additive-character changes
retained in the quartic functional equation to recover
$\eps_K(s,\Pi\times\tau_K,\psi_K)$.

When the residual Swan conductor is zero, the integral retains
matrix coefficients of a cuspidal representation of $\GL_2(k)$,
acting through reduction of $\GL_2(\OO_E)$
(Proposition~\ref{rev-period-prop-11}).
Proposition~\ref{rev-period-prop-15} treats a case in which
$\Pi$ and $\tau_K$ have the same break and leading residue but
different ordinary characters. When no approximation $x$ over $F$
makes the characters defined by $\beta$ and $T^{-a}x$ agree on
all of $H$, the proof tracks the successive congruence quotients
on which those characters still agree and evaluates the resulting
finite sums of matrix coefficients (Propositions~\ref{rev-period-prop-16},
\ref{rev-period-prop-18} and~\ref{rev-period-prop-22}).
Theorem~\ref{rev-period-complete} assembles the comparisons.

\subsubsection{One quadratic test selects the remaining unramified sign}

Return to $d=1$ and scalar-twist minimal Swan conductor $2m>2$ with
$m$ odd. The construction in \S\ref{subsec:intro-fourier} leaves two signs for
$\Lambda(Y)$, where $Y$ is a uniformizer of the quartic type field $L$.
Lemma~\ref{rev-even-standard-uniformizer}
gives corresponding candidates $\pi^\pm$ satisfying
\[
 \pi^-=\pi^+\otimes(\unr_F(-1)\circ\det).
\]
To distinguish $\pi^\pm$ by the criterion of
\S\ref{subsec:intro-theorem}, we need a quadratic test $\tau$ for which
$\pi^+\times\tau$ has odd conductor. Recall the Fourier input $V_0\otimes\lambda$ over
the tame extension $E/B$ of degree $m-2$, with
$B=k((b^{-1}))$, $\Sw_E(\lambda)=m$ and $r=\Sw_E(V_0)$ odd.
The test $\tau_{\mathrm{al}}$ of \S\ref{subsec:intro-fourier}
comes from applying the normalized quadratic Fourier construction
to $\Ind_{W_E}^{W_B}\lambda^{-1}$. In the matching summand the
inverse character cancels $\lambda$, exposing the odd contribution
$r$. The arithmetic calculation in Lemma~\ref{rev-even-quadratic-fourier}
and the automorphic calculation in Proposition~\ref{rev-even-aligned-period}
give independently
\[
 \Sw(\pi^+\times\tau_{\mathrm{al}})
   =\Sw(\Sigma\otimes\rec_{2,F}(\tau_{\mathrm{al}}))=2m+r.
\]
As in \S\ref{subsec:intro-theorem}, the tensor product has dimension
eight and no inertia invariants, so its Artin conductor is $8+2m+r$.
For the logarithmic additive character the exponent in the
unramified-twist formula is the Artin conductor minus eight, namely
$2m+r$, which is odd. Consequently
\[
 \eps(1/2,\pi^-\times\tau_{\mathrm{al}},\psi_F)
   =-\eps(1/2,\pi^+\times\tau_{\mathrm{al}},\psi_F).
\]

Parity shows that at most one of these candidates has the required epsilon
factor for $\tau_{\mathrm{al}}$. To show that one does and to identify
its sign, Proposition~\ref{rev-even-aligned-period} evaluates the
integral; its central value involves the uniformizer operator
$\Lambda(Y)$ through the matrix coefficient
$\langle\Lambda(Y)v,v\rangle$ of \S\ref{subsec:intro-fourier}.
Proposition~\ref{rev-even-aligned-sign} then compares the resulting factors
$\eps(1/2,\pi^\pm\times\tau_{\mathrm{al}},\psi_F)$ with
$\eps(1/2,\Sigma\otimes\rec_{2,F}(\tau_{\mathrm{al}}),\psi_F)$.
The resulting choice of $\xi_L$ in \S\ref{subsec:intro-fourier}
fixes the remaining sign of $\Lambda(Y)$ and is used for every subsequent test.

\subsection{Outline of the proof and local inputs}\runningguide{Introduction\quad\S\thesubsection\qquad Outline of the proof and local inputs}
\label{subsec:intro-assembly}
We now explain how the constructions and the comparisons combine to
prove Theorem~\ref{thm:main}, and which external results are used.

\subsubsection{Existence, the explicit inverse, and uniqueness}

We begin with the five cases in characteristic two.
The construction and the factor comparisons play distinct roles
in the proof of Theorem~\ref{thm:main}. First we need a partner
for \emph{every} input on each side. For $d=2,4$, both directions
recover a $\Gal(F_d/F)$-orbit of inducing representations
over $F_d$. On the Weil side the stabilizer $W_{F_d}$
of an irreducible constituent of $\Sigma|_{I_F}$ acts on the constituent's
space through $\Sigma_d$, and
$\Sigma\simeq\Ind_{W_{F_d}}^{W_F}\Sigma_d$.
On the automorphic side the corresponding inducing representation is
\[
     \Pi=\rec_{4/d,F_d}^{-1}(\nu_d^{-1}\otimes\Sigma_d).
\]
Changing the constituent conjugates $\Pi$ and leaves its algebraic
induction unchanged. Conversely the extended type of $\pi$ recovers precisely
this orbit (Proposition~\ref{prop:unramified-candidate-bijection}).
For $d=1$, Proposition~\ref{rev-irr-comparison} combines the three
Fourier constructions. Recovering the tame inducing pair $(E/B,\xi_{\rm FT})$,
the residues $(b_2,d_2)$ and tame twist $\chi$, or the rank-two
inducing pair $(E/B,V)$ gives the inverse in the odd, Swan-two,
and higher even cases, respectively. Covariance under twists
identifies the constructions on overlapping choices of minimal
representative. These recovery procedures make the two assignments
inverse to one another and establish bijectivity. Local converse
will then give uniqueness from the matching identities.

For $F/\mathbf Q_2$ finite, the odd-level inverse is an inverse
on classes of presentations. At even level it is first an inverse
at a fixed minimizing test. The argument with a common minimum
in \S\ref{sec:intromixed} removes that qualification. In odd
residue characteristic the inverse is already on admissible pairs.

The second task is to prove \eqref{eq:matching-relation}. The
comparisons listed in \S\ref{subsec:intro-five-cases} treat all
supercuspidal tests of ranks one and two. For the remaining generic
tests of rank two, namely irreducible principal series and twists
of Steinberg, multiplicativity expresses the gamma factor as a
product of two shifted character factors. The Euler factors of
$\pi\times\tau$ and $\Sigma\otimes\rec_{2,F}(\tau)$, and of their
duals, are again one. This follows from the segment
formulas on the automorphic side and the absence of inertia
invariants in the corresponding character twists on the Weil side.
Thus gamma-factor equality for these tests is also the required
epsilon-factor equality.

Finally, fix $\Sigma$ and suppose that two supercuspidals $\pi$
and $\pi'$ match it. They have the same central character
$\det\Sigma$ and the same gamma factors against all generic tests
of ranks one and two. Local converse \cite[Theorem~1.3]{JL}
gives $\pi\simeq\pi'$. This proves uniqueness of the inverse image
of each Weil parameter and hence of the bijection. The argument uses the explicit inverse to know that each
parameter occurs, since local converse itself compares only
automorphic representations.

Compatibility with scalar twists and with contragredients now
follows formally. For a scalar twist $\chi$,
transfer $\chi$ to the test $\tau$ on both sides of
\eqref{eq:matching-relation}; twisting preserves the class of
generic tests of ranks one and two. The central character of
$\pi\otimes(\chi\circ\det)$ is
$\omega_\pi\chi^4=\det(\Sigma\otimes\chi)$. Hence this
representation matches $\Sigma\otimes\chi$, whose inverse image
is unique. The dual identities similarly show that $\pi^\vee$
matches $\Sigma^\vee$, proving compatibility with contragredients.

\subsubsection{\texorpdfstring{The construction for all irreducible representations of $\GL_4(F)$}{The construction for all irreducible representations of GL4(F)}}

What remains when the quartic representation is not supercuspidal
is to keep track of monodromy and of the local factors of pairs
of lower ranks. Let $\pi_0$ be supercuspidal of rank $r$ and put
$\Sigma_0=\rec_{r,F}(\pi_0)$. For an integer $a\ge1$ with $ar\le4$,
write $\St(\pi_0,a)$ for the unique essentially square-integrable
subquotient of the normalized parabolic induction to $\GL_{ar}(F)$
of the segment
\[
       \bigl(\pi_0|\det|_F^{\,j-(a-1)/2}\bigr)_{0\le j<a}.
\]
The extension assigns to $\St(\pi_0,a)$ the Weil--Deligne parameter
$\Sigma_0\otimes\Sp_a$, where the special representation
$\Sp_a=(\varrho_a,N_a)$ has a basis $e_0,\ldots,e_{a-1}$ with
\[
 \varrho_a(w)e_j=|w|_F^{\,j-(a-1)/2}e_j,\qquad
 N_ae_j=e_{j+1}\quad(j<a-1),\qquad N_ae_{a-1}=0.
\]
In particular, $\ker N_a=\C e_{a-1}$. Since the Artin $L$-factor uses the inertia invariants in
the kernel of monodromy, this gives
\[
 L(s,\Sigma_0\otimes\Sp_a)
       =L(s+(a-1)/2,\Sigma_0).
\]
Omitting monodromy would give a product over the entire segment
instead of this single shifted factor. Monodromy also changes the
epsilon factor: for a Weil--Deligne representation $(\varrho,N)$
on $V$ the correction is
\[
 \eps(s,(\varrho,N),\psi_F)
 =\eps(s,\varrho,\psi_F)
   \det\!\left(-q^{-s}\varrho(\Phi_F)
      \mid V^{I_F}/(\ker N)^{I_F}\right).
\]
Both corrections are needed when extending the local-factor
identities to segments.

The Langlands classification \cite{Zelevinsky,Konno} and the
decomposition of Frobenius-semisimple Weil--Deligne representations
now give the two directions of the extension
(Proposition~\ref{rev-segments}). For $\pi_i$ supercuspidal of rank
$r_i$, with $\sum_i a_i r_i=4$, assign to the Langlands quotient
with factors $\St(\pi_i,a_i)$ the direct sum
\[
                \bigoplus_i\rec_{r_i,F}(\pi_i)\otimes\Sp_{a_i}.
\]
Conversely, decompose the parameter into these blocks, apply the inverse
supercuspidal correspondence to the irreducible Weil factor of each
block, and order the resulting segments by decreasing real exponent of $|\det|_F$ relative to
their unitary parts. Take the unique irreducible quotient of
their normalized parabolic induction. Uniqueness of the block
decomposition and of the Langlands data makes these two
procedures inverse. In each segment the exponents sum to zero,
so its central character is $\omega_{\pi_i}^{a_i}$, equal to
$\det(\rec_{r_i,F}(\pi_i)\otimes\Sp_{a_i})$; products give the
determinant identity for the full representation.
A block with $r_i=4$ occupies the entire dimension. All other
cases use only local class field theory and the lower-rank maps of
\cite{BHGL2,UedaGL3}.

For segments based on supercuspidals with parameters
$\Sigma_0$ and $\rho_0$, the decomposition
\[
 \Sp_a\otimes\Sp_b
   \simeq\bigoplus_{j=0}^{\min(a,b)-1}\Sp_{a+b-1-2j}
\]
matches the segment formulas of \cite{JPSS}. A summand $\Sp_c$
contributes the Euler factor
$L(s+(c-1)/2,\Sigma_0\otimes\rho_0)$.
The epsilon factors use the corresponding monodromy correction
above. These formulas and multiplicativity reduce comparison to
supercuspidal pairs, including pairs whose Euler factors can be
nontrivial. For nongeneric quotients the factors are defined using
the essentially square-integrable factors of their Langlands data.

Two further comparisons of pairs of lower rank are needed for the
constituents, namely those in Theorem~\ref{thm:constituents}. To see
the issue more explicitly in characteristic two, a quadratic test of
a rank-two constituent uses Corollary~\ref{cor:local-quadratic-pairs},
and a partition $3+1$ requires a cubic supercuspidal $\pi_3$ against
a quadratic test $\tau$.
The calculation uses $\pi_3^\vee\times\tau$; replacing $\pi_3$
by $\pi_3^\vee$ gives the comparison for $\pi_3\times\tau$.
For $\pi_3^\vee\times\tau$, twisting $\pi_3$ and $\tau$ by the same
character leaves the local factors unchanged. Since cubing is an
automorphism of the principal units in characteristic two, we may
make the central character of $\pi_3$ tame. Its Weil parameter is
then scalar-twist minimal: a character lowering its positive break must
have that break, and its cube would retain it in the twisted
determinant. This would give the determinant a larger break than
the twisted parameter, which is impossible
(Proposition~\ref{prop:cubic-quadratic-conductors}).

We can now compare the two breaks. A positive scalar-twist minimal
break from a totally ramified cubic field has denominator three,
whereas twice a quadratic
break is an integer. At a common positive break the cubic inducing
field is therefore unramified, and its leading residue has degree
three. If the quadratic leading residue is scalar, a simultaneous
twist removes it, lowering the quadratic break while preserving
the degree-three cubic residue. Otherwise the quadratic field is
unramified with a degree-two leading residue. The two residue
orbits are disjoint because $k_2\cap k_3=k$, so the leading
characters cannot cancel. Thus the equal-break case reduces
either to unequal breaks or to distinct leading characters.
Theorem~\ref{thm:local-cubic-quadratic-pairs} completes this last
comparison.

The distinction between a test and its dual enters again in
\S\ref{app:A4}, where the dual is on the quadratic factor. Write
$\rho_3$ and $\rho$ for the cubic and the quadratic input; in
\S\ref{app:A4} they are denoted $C$ and $T$, and the comparison of
$C\otimes T^\vee$ is written there as a calculation for $C\otimes S$
with $S=T^\vee$. A common twist of $\rho_3$ and $\rho$ therefore
acts by inverse twists on the two tensor factors. There are two
useful choices of twist. Twisting both inputs by the inverse of
$\det\rho_3/\det\rho$ equalizes their determinants, since their
ranks differ by one; this gives the conductor \eqref{calc:299a} in
every residue characteristic. For the signed comparison we instead
minimize the cubic and compare its depth with the actual depth of
the translated quadratic, which need not be minimal. When the
depths are equal, Corollary~\ref{cor:cubic-equal-scalar} explains
exactly when a further twist reduces the problem to unequal depths.
In particular no cube root of a principal character is needed in
residue characteristic three.

\subsubsection{External inputs and their roles}

The construction uses simple types \cite{BK} and algebraic induction
\cite[\S5]{BH14} to pass between representations and the field
characters and finite-dimensional actions used in the integrals.
The lower-rank correspondences convert the inducing data and the
tests between the automorphic and Weil sides. For the arithmetic
comparisons, Langlands's construction of local constants
\cite{Langlands} supplies the induction and additive-character
covariance laws (Lemma~\ref{lem:local-factor-covariance}). We use the
local proofs of the First and Second Main Lemmas
\cite{UedaFML,UedaSML} and the induction on the Galois group
in \cite[Chapters~13--19]{Langlands}.
Lemma~\ref{lem:local-factor-covariance} treats the Third and
Fourth Main Lemmas by finite field sums, the norm on the last
ramification quotient and the discriminant of a trace form.

For equal characteristic we use geometric stationary phase and
Fourier inversion \cite[\S\S2.3--2.4]{Laumon}. We construct
the inverse from the stationary components of \cite[Theorem~2.1]{UedaLFT}
and use the Witt Gauss line of \cite[Lemma~13.3]{UedaLFT}
for the scalar tests. The identification
of the Fourier determinant with an arithmetic constant is proved
in Theorem~\ref{thm:gl4-local-epsilon-bridge}. The determinant
calculation in \S\ref{loc:punctures} includes the actual stalks
on the auxiliary lines over the residue field. Thus the
equal-characteristic proofs do use cohomology on auxiliary curves
over finite fields, including the Fourier transform on the affine
line and the Grothendieck--Ogg--Shafarevich formula.

For the calculation over a finite extension of $\mathbf Q_p$ we
use the unit groups and lattice chains of that field. The argument
does not transport a rank-four correspondence across fields of
different characteristics. In particular, the integer $2$ in the
trace calculation of Chapter~\ref{ch:odd-start} keeps its valuation $v_F(2)$.
The lower-rank and Bushnell--Henniart inputs to both constructions
are specified in \S\ref{sec:inputs}.

\subsection{Conventions and organization of the paper}\label{subsec:comparison-guide}\runningguide{Introduction\quad\S\thesubsection\qquad Conventions and organization of the paper}

A change of test can affect the conductor, the value of the epsilon
factor, or both. The conventions in Table~\ref{tab:conventions} make
it possible to compare the calculations in the different parts of
the proof. There $Y$, $\Pi$ and $T_0$ are the notation of
\S\ref{sec:marks} for $\Sigma$, $\pi$ and $\rho_{\min}$. The body
also says compact, linear or type side for the automorphic side,
local constant for epsilon factor, scalar-minimal for scalar-twist
minimal, and parameter field for type field.

\begin{table}[htbp]
\centering
\small
\setlength{\tabcolsep}{4pt}
\renewcommand{\arraystretch}{1.18}
\begin{tabular}{@{}>{\raggedright\arraybackslash}p{.234\linewidth}
                    >{\raggedright\arraybackslash}p{.411\linewidth}
                    >{\raggedright\arraybackslash}p{.285\linewidth}@{}}
\hline
Notation & Meaning & Normalization\\
\hline
\(F_d,\ k_d\) & Unramified extension and its residue field &
\([F_d:F]=[k_d:k]=d\)\\
\(T,\ \varpi_F\) & Uniformizer of the ground field &
\(v_F(T)=1\)\\
\(\pp_E,\ U_E^j\) & Maximal ideal and units of level \(j>0\) &
\(U_E^j=1+\pp_E^j\)\\
\(a(V),\ \Sw(V)\) & Artin and Swan conductors &
\(a(V)-\Sw(V)=\dim(V/V^{I_F})\)\\
\(s_{\min}\) & Minimum of the quartic Swan conductor under scalar twists &
Minimum depth \(s_{\min}/4\)\\
\(d\) in Table~\ref{tab:all-cases} & Number of unramified self-twists &
Dimension of each inertia constituent \(4/d\)\\
\(Y,\ \Pi,\ T_0\) in \S\ref{sec:marks} &
Quartic parameter, quartic supercuspidal and minimizing quadratic test &
\(s_{\min}=2m,\ \Sw(T_0)=m\)\\
\(S(A,B)\) in \S\ref{sec:marks} &
Swan conductor of the pair with second factor dualized &
\(S(A,B)=\Sw(A\otimes B^\vee)\) on the Weil side\\
\hline
\end{tabular}
\caption{Conventions for the conductors and the tests.}\label{tab:conventions}
\end{table}

The two common choices of additive character account for an apparent
shift in the exponent of \(q\). If \(\psi^\circ\) has conductor
ideal \(\OO_F\), then \(x\mapsto\psi^\circ(T^{-1}x)\) has conductor
ideal \(\pp_F\). For a Weil representation \(V\) of dimension \(n\),
the exponent multiplying \(1/2-s\) in the epsilon factor changes
from \(a(V)\) to \(a(V)-n\), by the change of additive character.
If \(V^{I_F}=0\), this last integer is \(\Sw(V)\). For a pair of
equal ranks one must first account for the inertia invariants:
the corresponding exponent is \(\Sw(V)-\dim V^{I_F}\).
This explains why the common unramified lines are separated before
comparing quadratic pairs.

The paper is organized as follows. Part~\ref{part:common-inputs}
fixes the local normalizations and reduces the classification to
scalar minima; the reductions of \S\ref{subsec:inertia-roadmap} are
given in \S\ref{sec:normalizations} and
\S\ref{sec:fourier-preliminaries}. The constructions start from the inducing orbits of
\S\ref{sec:normalizations} and the admissible pairs of
\S\ref{sec:oddres}. For odd residue characteristic,
\S\ref{sec:oddlocal} and \S\S\ref{app:A3}--\ref{app:B2} give a
single construction over fields of either characteristic; the
correcting character is determined on the type by the scalar and
quadratic comparisons.

Part~\ref{part:equal} treats $F=k((T))$ in characteristic two. Its
first two chapters develop the tools used in the five constructions
of \S\ref{subsec:intro-five-cases}.
Sections~\ref{sec:quadratic-integral-tools}--%
\ref{sec:shared-ramified-quadratic-tools} construct Whittaker functions
for the comparisons, and \S\ref{sec:quadratic-pair-factors} compares
the Weil and automorphic local factors for pairs of rank-two
representations used in the quartic-by-quadratic calculations.
The five constructions occupy
Chapters~\ref{part:unramified-quartic}--\ref{part:higher-even}. When
inertia acts irreducibly, the initial data are specified in
\S\S\ref{sec:fourier}, \ref{rev-initial} and~\ref{rev-even-higher}.

Part~\ref{part:mixed} treats finite extensions of $\mathbf Q_2$, with the
initial data specified in \S\S\ref{sec:munr}--\ref{sec:medge}, and
Table~\ref{tab:mixed-proof} locates its principal statements. For
$p=2$ the unramified orbit map is common to the two constructions.
Its factor comparison over $k((T))$ is proved in
Chapters~\ref{part:unramified-quartic} and~\ref{part:unramified-quadratic},
and over a finite extension of $\mathbf Q_2$ in
Chapters~\ref{ch:tame} and~\ref{ch:half}. When inertia acts
irreducibly, the constructions in
Chapters~\ref{part:odd-inertia}--\ref{part:higher-even} and
Part~\ref{part:mixed} recover the entire extended character; in
particular they determine its value on a uniformizer.

Part~\ref{part:assembly} contains the comparisons of pairs of
lower rank (Theorem~\ref{thm:constituents}) and completes the proof.
The final step, in \S\ref{sec:assembly}, uses local converse on the
automorphic side and the inverses at a common choice of test on the
Weil side.

\makeatletter
\def\toclevel@section{1}
\def\toclevel@subsection{2}
\makeatother
\addtocontents{toc}{\protect\MainContents}
\part{Common local tools}\label{part:common-inputs}

\chapter{The correspondence and its local factors}\label{ch:local-factors}

We fix the normalization of local factors and determine the part of the
correspondence that can be recovered from inertia. If a quartic parameter
admits a nontrivial unramified self-twist, the main issue is to identify
the inducing orbit on the automorphic side. Proposition~\ref{prop:unramified-candidate-bijection}
does this for both possible inducing degrees.

\section{Local factors, inertia and unramified induction}\runningguide{Part \thepart\quad\S\thesection\qquad Local factors, inertia and unramified induction}
\label{sec:normalizations}

\subsection{Local constants and quadratic refinements}

\begin{definition}[Local notation and conductors]
\label{def:local-conductors}
For a finite extension $E/F$, write $\OO_E$, $\pp_E$, $k_E$, $q_E$,
and $\varpi_E$ for its ring of integers, maximal ideal, residue field,
residue cardinality, and a uniformizer. Put
\[
 U_E^0=\OO_E^\times,\qquad U_E^j=1+\pp_E^j\quad(j\ge1).
\]
For a quasi-character $\chi:E^\times\to\C^\times$, put
\[
 a_E(\chi)=\min\{j\ge0:\chi|_{U_E^j}=1\},\qquad
 \Sw_E(\chi)=\max\{a_E(\chi)-1,0\}.
\]
Thus $\chi$ is unramified if $a_E(\chi)=0$ and tame if
$a_E(\chi)\le1$. For a Weil representation $V$, its Artin and Swan
conductors satisfy
\[
 a_E(V)=\dim V-\dim V^{I_E}+\Sw_E(V).
\]
For a quartic supercuspidal $\pi$, define $a(\pi)$ by
\[
 \eps(s,\pi,\psi^\circ)=\eps(1/2,\pi,\psi^\circ)
                       q^{a(\pi)(1/2-s)},
 \qquad \Sw(\pi)=a(\pi)-4,
\]
where $\psi^\circ$ is trivial on $\OO_F$ and nontrivial on
$T^{-1}\OO_F$. For a supercuspidal test $\tau$ of rank $r=1,2$
define $a(\pi\times\tau)$ by the same exponent for the pair and set
$\Sw(\pi\times\tau)=a(\pi\times\tau)-4r$.
Write $F_d/F$ for the unramified extension of degree
$d$, with residue field $k_d$, and $p=\operatorname{char}k$.
\end{definition}

\begin{lemma}[Conductor and depth of a quartic supercuspidal]
\label{lem:quartic-analytic-swan-depth}
For every quartic supercuspidal $\pi$,
$\Sw(\pi)=4\operatorname{depth}(\pi)$. If a maximal simple type in
$\pi$ has positive-level stratum $[\mathfrak A,n,0,\beta]$, then
$\operatorname{depth}(\pi)=n/e(\mathfrak A)$, where
$e(\mathfrak A)$ is the period of the lattice chain over $F$.
\end{lemma}
\begin{proof}
Compare \cite[Propositions~2.5--2.6]{ABPSDepth}. We give a
direct argument using maximal simple types \cite{BK} and the
standard functional equation \cite{GJ}. With additive conductor
ideal $\pp_F$ the exponent is $\Sw(\pi)$ by scaling. Both
standard Euler factors are one.

Suppose a vector is fixed at depth $r+$ for weights $w_i$.
Use the indicator of this subgroup and a matrix coefficient
of the vector equal to one at the identity. The direct integral
is a nonzero constant. The additive lattice translated by the
identity has entry bounds $v_F(X_{ij})>r-w_i+w_j$. Its trace
dual has bounds $v_F(Y_{ij})\ge-r-w_i+w_j$. Hence on the dual
support $v_F(\det Y)\ge-4r$ by the permutation expansion.
A shell of valuation $d$ contributes a constant times $q^{ds}$
in the dual integral. Comparing Laurent coefficients in its
half-plane of convergence gives $\Sw(\pi)\le4r$.

Conversely, suppose the character $1+X\mapsto\psi(\tr(\beta X))$
occurs on $1+\frP^n$, with $n>0$ and $\beta$ shifting a chain
of period $e$ by exactly $-n$ onto itself. Use its inverse
on that group, extended by zero, and a coefficient of an
eigenvector normalized at one. The direct integral is again
constant and nonzero. By entrywise duality in a chain basis
the Fourier support is $\beta+\frP^{1-n}=\beta(1+\frP)$
for the positive Fourier sign. All determinants there have
valuation $-4n/e$, as $\beta^e$ shifts by $-n$ powers of $T$.
Thus $\Sw(\pi)=4n/e$. The vector is fixed at $(n/e)+$,
so the preceding bound gives depth $n/e$. A positive-level
maximal simple type supplies precisely such a character and shift.

At level zero choose a vector of the inflated finite cuspidal
type on $\GL_4(\OO_F)$ and use the indicator of the first
congruence subgroup. Dual support is integral. On each shell
with singular reduction, average the integrand under left
multiplication by the compact group. For fixed $Y$ on that shell
the phase $\psi(\tr(kY))$ is invariant under $k\mapsto ku$ for
lifts of the unipotent radical of the stabilizer of
$\operatorname{im}\bar Y$, since $\bar u\bar Y=\bar Y$.
Thus in $\pi(Y^{-1})\pi(u^{-1})\pi(k^{-1})$ the middle factor
averages the translated type vector to zero by cuspidality. For $\bar Y=0$ use the
whole compact group. Only determinant valuation zero remains,
giving $\Sw(\pi)=0$ as required.
\end{proof}

\begin{definition}[Additive characters]
\label{def:logarithmic-character}
Fix a nontrivial character $\Psi:k\to\C^\times$. On $F=k((T))$ put
\begin{equation}
 \psi_F(x)=\Psi\!\left(\Res_F(x\,dT/T)\right)
          =\Psi([T^0]x),\qquad \psi_m(x)=\psi_F(T^{-m}x)\quad(m\in\mathbf Z).
 \label{eq:residue-additive}
\end{equation}
More generally, for $E=k_E((u))$ and a differential $\omega$, put
\[
 \psi_{E,\omega}(y)=
 (\Psi\circ\Tr_{k_E/k})\!\left(\Res_E(y\omega)\right).
\]
The character $\psi_F$ is trivial on $T\OO_F$ and nontrivial on
$\OO_F$. If $E/F$ is unramified, then
$\psi_{E,dT/T}=\psi_F\circ\Tr_{E/F}$.
\end{definition}

\begin{definition}[Type characters and congruence restrictions]
\label{def:ordinary-coefficient}
A field label is a quasi-character $\xi:E^\times\to\C^\times$
of the type field $E$. Let $H=1+\mathfrak l$ be a congruence subgroup
of $\GL_r(F)$ and let $\theta$ be a character of $H$. An
\emph{ordinary coefficient} for $\theta$ on $H$ is a matrix $\beta\in M_r(F)$
such that
\[
 \theta(1+Y)=\psi_F(\tr(\beta Y))
                  \qquad(Y\in\mathfrak l).
\]
Then $\theta$ is ordinary on $H$. When $\mathfrak l=\frP^j$
for the radical
$\frP$ of the specified hereditary order, the chosen depth
$j$ is the ordinary cutoff. The restriction does not determine
the field label: an unramified twist changes its uniformizer value
and leaves every unit restriction unchanged. We write
$\mathsf K_j^{(r)}=1+T^jM_r(\OO_F)$ for $j\ge1$.
\end{definition}

\subsubsection{Induction and covariance of local factors}

Fix a lift $\Phi_F\in W_F$ of geometric Frobenius.  For
$z\in\C^\times$, let $\unr_F(z)$ be the unramified Weil
quasi-character with value $z$ on $\Phi_F$.

\begin{lemma}[Induction and change of additive character]
\label{lem:local-factor-covariance}
For a finite separable extension $E/F$ and a Weil representation $V$
of $W_E$, Langlands's induction constant satisfies
\[
 \eps(s,\Ind_{W_E}^{W_F}V,\psi_F)
 =\lambda_{E/F}(\psi_F)^{\dim V}
       \eps(s,V,\psi_F\circ\Tr_{E/F}).
\]
For an $N$-dimensional Weil representation $U$ and
$\psi_F^a(x)=\psi_F(ax)$, $a\in F^\times$, one has
\[
 \eps(s,U,\psi_F^a)
 =\det(U)(a)|a|_F^{N(s-1/2)}\eps(s,U,\psi_F).
\]
For $\pi$ and $\tau$ of ranks $n$ and $r$, the corresponding
multiplier for $\pi\times\tau$ is
$\omega_\pi(a)^r\omega_\tau(a)^n|a|_F^{nr(s-1/2)}$.
All additive measures are self-dual.
\end{lemma}
\begin{proof}
We specify the arithmetic inputs to
\cite[Theorem~A]{Langlands}. The prime cyclic norm identity
is \cite[Theorem~1.1]{UedaFML}. In the bicyclic case of
\cite[Lemma~12.1]{Langlands}, the common invariant character
does not descend by the ground norm. Thus the compatible
characters are primitive in the sense of
\cite[Theorem~1.1]{UedaSML}. Their local constants there
use the inverse multiplicative character in the Gauss sum
and the same additive character as here. The product over
the norm characters includes the trivial character, whose
central constant is one. These two identities concern
characters alone. We verify the remaining two identities
of \cite[Lemmas~13.3 and~14.1]{Langlands} locally, starting
with the wild case, within the induction on the Galois degree. This will also specify where one may already use
induction of constants.

\proofstep{1}{The primitive wild extension}
Write \(G=\Gal(K/F)=C\rtimes H\) as in
\cite[Chapters~13--14]{Langlands}, with \(H\ne1\) and \(C\)
abelian, nontrivial and contained in every nontrivial normal
subgroup. Put \(E=K^H,\ L=K^C\). The last ramification group
is \(C\), elementary abelian of order \(P\) a power of the
residue characteristic \(p\). The action of \(H\) is faithful
and irreducible. The normal wild inertia fixes a nonzero vector
in \(C\), hence acts trivially and equals \(C\). Write \(t\)
for its last lower break and \(e\) for the order of tame
inertia. On the last group conjugation by a tame inertia
element acts by the \(t\)-th power of its uniformizer ratio,
as follows by reducing \((\sigma z-z)/z^{t+1}\) for a
uniformizer \(z\) of \(K\). Faithfulness gives \((e,t)=1\).
Put \(N=(P-1)/e,\ D=Nt\). The extension \(E/F\) is totally
ramified of degree \(P\) and its different exponent is
\(P-1+D\), by the tower formula through \(K\).

For an \(H\)-orbit representative \(\mu\in\widehat C\)
put \(F_\mu=K^{C H_\mu}\), with \(H_\mu\) its stabilizer.
Extend \(\mu\) trivially across \(H_\mu\) to \(\mu'\).
For \(\mu\ne1\), the extension \(F_\mu/F\) has ramification
index \(e\), and \(L/F_\mu\) is unramified. Write
\(\chi_X=\chi\circ N_{X/F}\) and let \(w_X\) denote the
central constant with the trace additive character. We must show
\[
 \rho(\chi)=
 \frac{w_E(\chi_E)}
 {w_F(\chi)\displaystyle\prod_{\mu\ne1}
       w_{F_\mu}(\mu'\chi_{F_\mu})/w_{F_\mu}(\mu')}=1,
\]
where products use the chosen orbits. Additive scaling cancels
by the norm degrees, so take conductor ideal \(\pp_F\) and
the canonical residue character defined by absolute trace.

\proofstep{2}{The norm on the last ramification quotient}
Choose a uniformizer \(\pi_E\) and put
\(\pi_F=N_{E/F}\pi_E\). After enlarging the unramified
constants we can take \(z^e=\pi_E\) and
\(\tau=N_{K/L}z\), so \(\tau^e=\pi_F\) and
\(z^P/\tau\equiv1\) in the residue field. Here \(K,L\)
in the norm are extended by the same sufficiently large
unramified field. If \(f,g\) are the minimal polynomials of
\(\pi_E,z\) over \(F,L\), respectively, put
\[
 s_0=\overline{f'(\pi_E)/\pi_E^{P-1+D}}
     =\overline{g'(z)/z^{(P-1)(t+1)}}\in k^\times .
\]
Indeed each difference of conjugate \(e\)-th powers divided
by the corresponding difference is \(e z^{e-1}\) to leading
order, and \(e^{P-1}=1\) in \(k\).

The norm \(K/L\) at grade \(t\), in these coordinates, is
an additive polynomial
\[
 R(X)=\sum_{i=0}^a b_i X^{p^i},\qquad
 P=p^a,\quad b_a=1,\quad b_0=s_0 .
\]
Here are details of the filtration calculation. In the
expansion of \(N(1+x)\), \(v_K(x)=j>0\), a term on an
\(i\)-element subset of \(C\) with stabilizer of order \(d\)
has orbit sum of valuation in \(L\) at least
\[
 \left\lceil\frac{ij+(P-d)t}{P}\right\rceil .
\]
Indeed it is a trace from the fixed field of the stabilizer,
of an element of valuation \(ij/d\) there. The quotient
extension has the single break \(t\) by upper numbering, so
the trace bound follows from its different. Since \(d\le i\),
for \(j<t\) only the full product contributes at grade \(j\).
For \(j>t\) and \(j+(P-1)t=Pl\) only the linear term
contributes at grade \(l\), with coefficient \(s_0\) by
\(\Tr(z^{P-1}/g'(z))=1\). In both cases the next grade
maps strictly deeper. At \(j=t\) only \(i=d\) can contribute,
giving the displayed polynomial by taking \(x=z^t X\)
with constant lifts. The linear term uses the same trace
identity. These computations persist over every further
constant extension.

Identify the characters of \(C\) by reciprocity with their
leading coefficients \(m\) at \(\tau^t\) relative to
absolute trace. This gives \(P\) distinct coefficients,
including zero, since every nontrivial character has break
\(t\). By norm triviality they annihilate \(R\) under trace
pairing over every sufficiently divisible constant degree.
Consequently their set \(M\) is the full root set of
\[
 (R^*(X))^P=\sum_{i=0}^a (b_i X)^{P/p^i},
 \qquad R^*(X)=\sum_i(b_iX)^{1/p^i}.
\]
Indeed the adjoint under absolute trace is \(R^*\) and the
polynomial has degree \(P\) and derivative one. In particular
\[
 \prod_{m\in M}(X+m)=s_0^{-P}(R^*(X))^P .
\]
Tame inertia acts on the nonzero coefficients by all
\(e\)-th roots of unity. A lift of residue Frobenius fixing
\(\tau\) acts by residue Frobenius. In particular the
distinct \(y=m^e\), \(m\ne0\), form a set of size \(N\),
whose Frobenius orbits correspond to the nontrivial \(\mu\)
above, with lengths \([k_{F_\mu}:k]\). Take a uniformizer
\(\pi_\mu\) with \(\pi_\mu^e=u_\mu\pi_F\) for a residue
unit lift \(u_\mu\) in \(F_\mu\), by Hensel's lemma.
If \(\lambda_\mu\) is the leading coefficient of \(\mu'\)
at \(\pi_\mu^t\), then
\[
 y=\lambda_\mu^e\bar u_\mu^{-t}.
\]
This follows by unramified norm pullback, using the ratio
\(\pi_\mu/\tau\). Below we omit bars on residue units.

\proofstep{3}{Removing tame and unramified twists}
Suppose first that \(\chi\) has positive break \(h\) and
leading coefficient \(c\) at \(\pi_F^h\). The break \(j_E\)
and coefficient \(c_E\) of \(\chi_E\) are
\[
 (j_E,c_E)=
 \begin{cases}
 (h,c^{1/P})& eh<t,\\
 (Ph-D,s_0 c)& eh>t,\\
 (t,R^*(c))& eh=t .
 \end{cases}
\]
Indeed \(N_{K/L}|_E=N_{E/F}\), and a grade \(j_E\) in
\(E\) has grade \(e j_E\) in \(K\). Equality requires \(e=1\),
when \(M\cap k=0\) since \(H\) acts irreducibly and
nontrivially on the dual and is generated by Frobenius.
On \(F_\mu\) the product \(\mu'\chi_{F_\mu}\) has break
\(l=\max(t,eh)\) and coefficient \(d_\mu\) equal to
\(\lambda_\mu\) below the crossing, \(e c u_\mu^h\)
above it, and their sum at equality. At equality choose
\(\pi_\mu=\pi_F\). There is no cancellation by the same
fixed-vector argument.

For a field \(X\) with uniformizer \(\pi_X\), let the trace
additive character have conductor ideal \(\pp_X^{1-b}\)
and residue coefficient \(s_X\) at \(\pi_X^{-b}\).
For \(F,E,F_\mu\) the pairs \((b,s_X)\) are
\((0,1),(D,s_0),(0,e)\), by the different and the trace
identity above. For a line of positive break \(j\) and
coefficient \(d\), the Tate integral has its shell at
valuation \(-j-b\), with unit part reducing to \(d/s_X\)
by averaging over \(U_X^j\). Twisting by a tame character
therefore evaluates it at \(\pi_X^{j+b}s_X/d\).
In particular the unramified powers cancel in \(\rho\)
since \(j_E+D=h+N(l-t)\). For a tame or unramified
\(\chi\) itself the exponent comparison is \(D=Nt\)
for the extra denominator terms, each of break \(t\).

For a residue character trivial on \(\pi_F\) the required
equality of arguments on twisting a wild \(\chi\) is
\[
 (s_0/c_E)^P
 =c^{-1}\prod_{\mu\ne1} N_{k_{F_\mu}/k}
 \left((-1)^{(e-1)l}u_\mu^l(e/d_\mu)^e\right).
\]
Here the sign is the leading unit of the norm of a tame
uniformizer. Below the crossing the product is
\(e^{P-1}(\prod_{m\ne0}m)^{-1}=s_0^P\), since
\((e-1)t\equiv e-1\bmod 2\). Above it each factor inside
the norm is \(c^{-e}\). At equality the right side is
\(\prod_{m\in M}(c+m)^{-1}\). All three formulas now follow
from Step 2. For a nontrivial pure residue character \(\xi\),
the ratio \(w_E(\xi_E)/w_F(\xi)\) is \(\xi(s_0^P)\):
the two residue sums agree after scaling by \(s_0\) and
using invariance of absolute trace under \(P\)-th powering.
This is exactly the product below the crossing. Thus
\(\rho\) is one on tame characters and invariant under
all tame twists.

\proofstep{4}{The sign of the middle sum}
We can now take \(\chi\) of \(p\)-power order. For such a
line of positive break \(j\), its central constant modulo
roots of \(p\)-power order is one for odd \(j\). For even
\(j\) and odd \(p\) it is
\[
 G_{k_X}(d)=|k_X|^{-1/2}\sum_{x\in k_X}\Psi_X(dx^2/2)
\]
with \(\Psi_X\) the canonical residue character. For \(p=2\)
the class is again one. Indeed average the Tate sum over
\(U_X^{\lfloor j/2\rfloor+1}\). Its ordinary linear
coefficient fixes one unit coset modulo
\(U_X^{\lceil j/2\rceil}\). At even \(j\) the remaining
normalized sum is of a quadratic function with polarization
\(\Psi_X(dxy)\), by multiplying two middle units in the
inverse character. In odd characteristic complete the square.
In characteristic two, if the function is \(Q\), normalized
by \(Q(0)=1\), then \(Q(x)^2=\Psi_X(dx^2)\) is linear.
Writing this as \(\Psi_X(dax)\), the square of the normalized
sum is \(Q(a)\) by summing first over \(x+y\) and using
orthogonality. This proves the assertions.

Assume \(p\) odd. Write \(\epsilon\) for the quadratic
character of \(k^\times\), \(\mathcal G=G_k(1)\), so
\(G_k(c)=\epsilon(c)\mathcal G,\ \mathcal G^2=\epsilon(-1)\).
Put \(A=s_0^{-P}\) and \(B(Y)=\prod_y(Y-y)\).
Then \(XB(X^e)=A(R^*(X))^P\), so \(B(0)=A\) and
\(e y B'(y)=A\). Thus for nonzero coefficients \(d_\mu\)
\[
 \prod_{\mu\ne1}G_{k_{F_\mu}}(d_\mu)
 =\mathcal G^N\epsilon\left(
 (-1)^{N(N+1)/2}e^{-N}A^{N-1}
 \prod_{\mu\ne1}N_{k_{F_\mu}/k}(d_\mu)\right).
\]
Indeed diagonalize the trace form on \(k[Y]/B\) weighted
by these coefficients. Its determinant in the power basis
is the product of their norms times the discriminant
\((-1)^{N(N-1)/2}\prod_y B'(y)\).
This keeps the signs of all residue extensions.

When \(t\) is even, \(e\) is odd and
\(\prod N(\lambda_\mu)\) has square class
\(\prod y=(-1)^N A\). Since \(N\) is even the displayed
product for the untwisted lines is one. For odd \(t\) they
have no middle sum. Below the crossing the twisted factors
cancel these and \(G_k(c^{1/P})=G_k(c)\) if needed.
At equality only even \(t\) needs consideration. Here \(e=1\)
and including the ground coefficient gives product of
coefficients \(A(R^*(c))^P\). The formula, multiplied by
\(G_k(c)\) for the ground line, therefore gives
\(G_k(R^*(c))\).

Above the crossing, if \(eh\) is odd, then \(N\) is even
and both \(h,j_E\) are odd. Otherwise the product for
\(d_\mu=e c u_\mu^h\) is
\[
 G_k(c)^N\epsilon\left(
 (-1)^{N(N+1)/2}A^{N-1}
 \left(\prod_{\mu\ne1}N_{k_{F_\mu}/k}(u_\mu)\right)^h\right).
\]
For even \(h\), multiply by \(G_k(c)\). The result is
\(G_k(s_0 c)\) if \(N\) is even and one if \(N\) is odd.
For odd \(h\) here, \(e\) is even and \(t\) odd, so the
unit product has square class \((-1)^N A\). The result is
one if \(N\) is even and \(G_k(s_0 c)\) if \(N\) is odd.
These are precisely the signs for \(j_E=Ph-Nt\).
Thus \(\rho(\chi)\) always has \(p\)-power order.

\proofstep{5}{Induction at smaller degrees}
For an \(H\)-representation \(V\), write
\(b_X(U)=w_X(U\chi_X)/w_X(U)\) and set
\[
 D_\chi(V)=
 \frac{b_E(V)}
 {\displaystyle\prod_{\mu\in\widehat C/H}
 b_{F_\mu}(\mu'\otimes V|_{H_\mu})}.
\]
Here we use inflation through \(H=\Gal(K/E)\) upstairs
and through \(H_\mu=\Gal(L/F_\mu)\) for the restriction
in the denominator. Include the trivial orbit, contributing
\(b_F(V)\) via \(L/F\). Thus all constants are available
from smaller degrees, using \(K/E,L/F\) and \(K/F_\mu\)
for nontrivial \(\mu\). In particular \(D_\chi(1)=\rho(\chi)\).

If \(V=\Ind_{H'}^H V'\) for a proper subgroup \(H'\), then
\(D_\chi(V)=1\). Indeed put \(E'=K^{H'}\) and
\(F'=K^{CH'}\). Induction in the numerator gives
\(b_{E'}(V')\). In the denominator Mackey restriction
splits each orbit into the \(H'\)-orbits, with the same
extensions trivial on the new stabilizers. For each piece
the induction constants cancel in the quotient. This gives
the analogous product over \(F'\), which equals
\(b_{E'}(V')\) by induction for \(K/F'\): the permutation
representation on \(CH'/H'\) splits by Fourier expansion on
\(C\) into precisely the inductions of those extensions.
Tensor with \(V'\) inflated through \(H'\). All three uses
of induction have strictly smaller Galois degree, including
the trivial orbit where one uses \(L/F\).

For any linear character \(\nu\) of \(H\), inflated to the
ground field through \(L/F\), we have
\(D_\chi(\nu)=\rho(\chi\nu)/\rho(\nu)=\rho(\chi)\)
by Step 3 since \(L/F\) is tame.
If \([H:I]\), for tame inertia \(I\), has a prime divisor
\(\ell\ne p\), induce the trivial character from the kernel
of a quotient of order \(\ell\). This gives
\(\rho(\chi)^\ell=1\). Otherwise \(I\) is a normal cyclic
Hall subgroup. It is nontrivial since a \(p\)-group cannot
act faithfully and irreducibly here. Induce from a complement
to \(I\). Fourier expansion on \(I\) gives proper inductions
for all nonfixed characters and one linear character for
each fixed character. Their number divides \(|I|\), since
they form a subgroup of \(\widehat I\). Multiplicativity of
\(D_\chi\) again gives an exponent prime to \(p\).
Together with Step 4 this proves the wild identity.

\proofstep{6}{The primitive tame extension}
Keep the group hypotheses of Step 1, now with tame
ramification. Inertia is cyclic and equals \(C\), since it
contains \(C\) and centralizes it. Thus \(|C|=\ell\) is
prime, \(\ell\ne p\), and \(H\) is cyclic of order
\(f=\operatorname{ord}_\ell(q)>1\), by faithful Frobenius
action. In particular \(\ell\) is odd. Choose
\(\pi_E^\ell=\pi_F\) by the tame uniformizer construction,
choosing the ground uniformizer accordingly. Then
\(N_{E/F}\pi_E=\pi_F\). All nontrivial orbits have size
\(f\) and \(F_\mu=L\) is unramified of degree \(f\).
The characters \(\mu'\) run through representatives of the
Frobenius orbits of nontrivial residue characters of order
\(\ell\). They are trivial on \(\pi_F=N_{K/L}\pi_E\),
and on \(k^\times\) since \(\ell\nmid q-1\).
Use the same normalization of \(\psi_F\). The trace
character on \(E\) has conductor ideal \(\pp_E\) and
residue coefficient \(\ell\).

First take \(\chi\) tame. Its unramified part cancels since
the norm of \(\pi_E\) is \(\pi_F\) and the nontrivial orbit
terms have conductor one. For a residue character \(\xi\),
write \(\xi_n,\Psi_n\) for norm and trace lifts to \(k_n\),
and \(g_n(\nu)=\sum_{x\in k_n^\times}\nu^{-1}(x)\Psi_n(x)\).
We claim
\[
 \xi(\ell)^\ell g_1(\xi^\ell)=
 g_1(\xi)\prod_{\mu\ne1}
       \frac{g_f(\mu'\xi_f)}{g_f(\mu')}.
\]
Indeed form the formal series
\[
 \exp\left(\sum_{n\ge1}\frac{Z^n}{n}
 \sum_{x\in k_n^\times}\xi_n(x)^{-\ell}\Psi_n(x^\ell)\right).
\]
By character orthogonality on the power map it equals
\((1+g_1(\xi)Z)\prod_{\mu\ne1}(1+g_f(\mu'\xi_f)Z^f)\).
Here the nontrivial characters occur only for \(f\mid n\),
each orbit contributing \(f\) equal sums. The lifting rule
for a degree \(d\) extension is \(g\mapsto(-1)^{d-1}g^d\).
To see this, use the same exponential series for the first
power over the starting field. Grouping roots by Frobenius
orbit and expanding the geometric series at each orbit gives
a sum over monic polynomials with nonzero constant term.
The weight is the inverse character of the product of roots
times the additive character of their sum. In degrees at
least two the sum of roots varies freely at fixed product,
giving \(1+gZ\). Taking logarithms gives the rule.

For the \(\ell\)-th power series the same expansion uses
the sum of the \(\ell\)-th powers. In degree \(\ell\)
Newton's formula gives \(\ell\) times the product of roots
plus a polynomial in the other elementary coefficients.
Thus the coefficient of \(Z^\ell\) is a constant independent
of \(\xi\) times \(\xi(\ell)^\ell g_1(\xi^\ell)\).
Compare with \(\xi=1\), using \(g_1(1)=-1\), to obtain
the claim. For \(\xi\ne1\) both ground and totally ramified
sums have normalization \(q^{-1/2}\), so this proves
\(\rho(\chi)=1\). For \(\xi=1\) this follows immediately.

Now let \(\chi\) have positive break \(h\), and set
\(r=(\ell-1)/f\). Tame variation at the stationary unit
gives \(w_L(\mu'\chi_L)=w_L(\chi_L)\), since that residue
unit lies in \(k^\times\). Also \(\prod_{\mu\ne1}w_L(\mu')=1\).
For odd \(f\) pair the inverse orbits. For even \(f\) each
character is trivial on \(k_{f/2}^\times\) and on any
nonzero trace-zero element over this subfield, since its
square lies in the subfield. Summing over trace fibres gives
\(g_f(\mu')=q^{f/2}\). In detail the fibre at zero contributes
\(q^{f/2}-1\), and each nonzero fibre has multiplicative
sum \(-1\). Unramified lifting gives
\[
 w_L(\chi_L)=(-1)^{(f-1)(h+1)}w_F(\chi)^f .
\]
For prime degree this is the First Main Lemma, since the
unramified twisting exponents of the numerator and denominator
differ by \(h+1\). Iterate through a prime tower.

For the totally ramified side choose an ordinary coefficient
\(c\) of valuation \(-h\) for \(\chi\) on
\(U_F^{\lfloor h/2\rfloor+1}\). It works unchanged on
\(U_E^{\lfloor\ell h/2\rfloor+1}\), since all norm terms
of degree at least two there have ground valuation \(>h\).
Thus the break is \(\ell h\) and the stationary factor
\(\chi(c)^{-1}\psi_F(c)\) occurs to power \(\ell\).
For odd \(h\) there is no middle sum, as required. For
even \(h\) the middle representatives use
\(\pi_E^{\ell h/2}=\pi_F^{h/2}\). Thus the middle function
\(Q\) over \(k\) is replaced by \(Q^\ell\), including its
linear part. Write \(G(Q)\) for its normalized sum. We need
\[
 G(Q^\ell)/G(Q)^\ell=(-1)^{\ell-1-r},
\]
the sign of the permutation \(x\mapsto qx\) modulo \(\ell\).
For odd \(p\) completion of the square gives
\(\epsilon(\ell)\epsilon(-1)^{(\ell-1)/2}\).
This is the Frobenius sign on the roots of \(X^\ell-1\)
by its discriminant \((-1)^{(\ell-1)/2}\ell^\ell\).
For \(p=2\), write the polarization as
\(\Psi_1(dxy)\). In Step 4 we then have \(a=d^{-1/2}\),
so \(G(Q)^4=(-1)^{[k:\mathbf F_2]}\). As \(Q^4=1\),
the ratio is \((-1)^{[k:\mathbf F_2](\ell^2-1)/8}\).
Indeed \(Q^\ell=Q\) or \(\overline Q\) according to
\(\ell\bmod4\). Doubling the pairs
\(\{\pm i\}\), \(1\le i\le(\ell-1)/2\), reverses precisely
\((\ell-1)/2-\lfloor\ell/4\rfloor\) of their orientations,
of parity \((\ell^2-1)/8\). This gives the same sign.
Since \(r(f-1)=\ell-1-r\), the unramified factors supply
exactly this quotient. This proves the tame identity.

\proofstep{7}{The tower rule}
We detail the passage to the inducing relations of
\cite[Chapters~15--19]{Langlands}. For a finite Galois
extension \(K/F\) we seek nonzero numbers \(\lambda(X/F)\)
for intermediate fields, with \(\lambda(F/F)=1\), such that
\[
 \Ind_{W_X}^{W_F}\theta\quad\longmapsto\quad
 w_X(\theta)\lambda(X/F)
\]
respects all integral additive relations multiplicatively.
Here the \(w_X\) on lines are Tate constants. For smaller
Galois degrees assume this assertion and the tower rule,
starting with degree one. In particular Brauer induction
already gives constants for representations of those finite
groups tensored by any ground character, as used in Step 5.
Indeed decompose into induced lines and apply the assignment
termwise. In a further induction the tower rule contributes
one ground factor per dimension, so it cancels in ratios of
equal ranks.

Write \(G=\Gal(K/F)\), now arbitrary and nontrivial. It
is solvable by the ramification filtration. Choose a minimal
nontrivial normal subgroup \(C\), elementary abelian, and put
\(L=K^C\). For \(E=K^H\) decompose \(\Ind_H^G 1\) first
over \(CH\) by Fourier expansion on \(C/(C\cap H)\).
For each \(H\)-orbit representative \(\mu\) on its dual,
the corresponding weight has stabilizer \(CH_\mu\), with
character \(\mu'(ch)=\mu(c)\) there. Thus define
\[
 \lambda(E/F)=
 \prod_\mu w_{F_\mu}(\mu')\lambda(F_\mu/F),
 \qquad F_\mu=K^{CH_\mu}\subset L,
\]
using the smaller system for \(L/F\) on the right.
This prescription is conjugation invariant. It agrees with
every proper normal subextension \(K^J/F\) containing \(E\):
then \(J\subset H\), and \([J,C]\subset H\cap C\)
implies \(J\subset H_\mu\) and \(\mu'|_J=1\).
The decomposition holds in \(G/J\), and the smaller
systems agree on the intersection of the two normal fields.
There is also uniqueness even when testing only relations
of induced characters of the finite group. Indeed the ratio
of two solutions, restricted to subgroups containing \(C\),
is one by uniqueness for \(G/C\), and the same Fourier
decomposition then gives one everywhere. This ratio argument
applies to any finite solvable group.

Put \(F'=K^{CH}\). For \(CH<G\) the definition gives
\[
 \lambda(E/F)=\lambda(E/F')\lambda(F'/F)^{[E:F']}.
\]
Indeed use the same orbit decomposition over \(F'\), then
the tower rule within \(L/F\). This also works with any
\(B\subset H\) in place of \(H\) and the same intermediate
field \(F'\), by expanding first over \(CB\subset CH\).
The tower rule over \(F'\) therefore proves it through \(E\).

It remains to consider \(CH=G,\ H<G\). Now \(H\cap C\)
is normal in \(G\), hence trivial. For any linear character
\(\nu\) of \(H\), extended trivially across \(C\), the
Fourier decomposition twisted by \(\nu\) and any ground
character \(\chi\) respects the above values. Indeed if the action on \(C\) has nontrivial kernel,
this kernel is normal in \(G\) and the relation holds in
a smaller quotient. For \(H=1\) this is the First Main
Lemma since \(G=C\) then has prime order. In the faithful
case with \(H\ne1\) every nontrivial normal subgroup contains
\(C\), since a disjoint normal subgroup would centralize
\(C\). The required equality is exactly \(\rho(\nu\chi)=1\)
from Steps 1--6.

For \(B<H\), a linear character of \(B\) extends trivially
across \(C\) in \(CB\). The same twisted decomposition
respects the values by induction over \(K^{CB}\) and the
tower rule just proved through \(K^{CB}\). Thus any finite
character relation induced from subgroups \(B\subseteq H\)
to \(H\), induced further to \(G\), has equal products:
after the decompositions all inducing fields lie in \(L\).
Indeed each inducing line there factors through the relative
Weil group for \(L\), since it kills the commutator of \(W_L\).
Consequently
\(\lambda(K^B/F)\lambda(E/F)^{-[H:B]}\)
satisfies the finite relations for \(H\), by equality of
dimensions. Uniqueness gives \(\lambda(K^B/E)\), proving
the tower rule.

\proofstep{8}{Relations among induced characters}
Group the summands of a relation according to the \(G\)-orbit
of the restriction of their inducing characters to \(W_K\).
After conjugation fix a common restriction \(\Theta\).
If its stabilizer is proper, the \(\Theta\)-space on each
side is the sum of the corresponding inductions to this
stabilizer's inverse image, by the coset formula. Use
induction there and the tower rule, the ground powers
cancelling by dimension. Thus assume \(\Theta\) invariant.

If \(\Theta\) extends to \(W_F\), remove that common twist
for the decomposition and put it back on every term. The
remaining inducing lines are characters \(\theta\) of \(H\).
When \(CH=G\) and \(H<G\) use the twisted decomposition
of Step 7, valid also with the common ground twist by the
same proof. For \(CH<G\), decompose over \(CH\) on the
extensions \(\mu\) of \(\theta|_{C\cap H}\) to \(C\).
Each weight occurs once and the stabilizer character is
\(ch\mapsto\mu(c)\theta(h)\), as seen by evaluating the
weight function at the identity. This uses only the smaller
extension over \(K^{CH}\). All resulting fields, including
\(F\) itself for \(H=G\), lie in \(L\), so induction for
\(L/F\) suffices.

Suppose next that \(\Theta\) does not extend and \(G\) is
nilpotent. Then \(C\) is central of prime order \(\ell\).
We need only move a summand with \(C\not\subset H\) to
fields inside \(L\). Over \(F'=K^{CH}\) we have
\(CH=C\times H\). If the line on \(W_E\) is invariant
under \(C\), it extends over the cyclic quotient by choosing
an \(\ell\)-th root for a generator. The resulting sum of
lines over \(F'\) has the required value by the First Main
Lemma and the tower rule. Otherwise a generator of \(C\)
changes the line by a nontrivial character \(\alpha\) of
\(H\), since \(\Theta\) is invariant. This character has
order \(\ell\), as \(C\) acts trivially on \(H\).
Put \(M=K^{\ker\alpha}\). Then \(M/F'\) is bicyclic of
degree \(\ell^2\), and the restriction to \(W_M\) is
invariant and primitive. Indeed a descent to \(W_{F'}\)
would leave on \(W_E\) only a character of \(H/\ker\alpha\),
fixed by \(C\). Extend the restriction instead to the Weil
group of \(M^C\subset L\). The two inductions to \(W_{F'}\)
are irreducible by the distinct conjugates and coincide
by Mackey restriction, since their characters agree on
\(W_M\). Their values agree by the Second Main Lemma.
Here the two prime cyclic \(\lambda\)-factors are the
products over the norm characters by the permutation
decomposition. The tower rule completes this reduction.

Finally if \(\Theta\) does not extend and \(G\) is not
nilpotent, all inducing fields \(E\) strictly contain \(F\).
Expand the trivial representation of \(G\) by integral
Brauer induction from linear characters of elementary,
hence proper, subgroups with fixed fields \(B\).
Tensor the given relation with this expansion.
For each pair \(E,B\) use the double cosets to express the
tensor product by inductions from the composita
\(E\,{}^gB\), with the product of the restricted characters.
Computing first over \(E\) recovers the original values
after multiplying with the Brauer exponents, since the
restricted expansion is the trivial representation.
Computing first over \(B\) gives equal products by the
given relation restricted to \(W_B\) and tensored with its
Brauer character. These computations use only \(K/E\)
and \(K/B\). They agree term by term by conjugation and
the tower rule. This completes the induction.

\proofstep{9}{Weil representations and covariance}
Passing to larger finite Galois extensions preserves the
values by the normal subextension property. Every irreducible
Weil representation becomes finite after an unramified twist:
a power of Frobenius centralizes its finite inertia image,
hence acts by a scalar. Brauer induction and unramified
twisting therefore give a presentation by induced lines.
The relations just proved give independence, and transitivity
of induction and the tower rule give the asserted induction
formula at the centre. This is the construction of
\cite[Chapter~2]{Langlands}.

For additive covariance, let \(d_{E/F}\) be the determinant
of the permutation representation on the embeddings of \(E\).
For a character \(\theta\) of \(E^\times\), the determinant
of its induction at \(a\) is \(d_{E/F}(a)\theta(a)\), by
transfer. Consequently replacing \(\lambda_{E/F}(\psi_F)\)
by \(d_{E/F}(a)\lambda_{E/F}(\psi_F)\) and the additive
character by \(\psi_F^a\) multiplies each inducing term
at the centre by its determinant at \(a\), by Tate's
formula. Products on both sides of every relation acquire
the same multiplier. Uniqueness in Theorem~2.1 identifies
the new constants, and multiplication on a Brauer expression
gives the covariance for \(U\). Finally the twist
\(|\cdot|_F^{s-1/2}\) restricts to \(|\cdot|_E^{s-1/2}\)
and commutes with induction. This gives both identities
with the indicated powers for all \(s\).

The automorphic covariance follows by changing the additive character
in the local Rankin--Selberg functional equation \cite{JPSS}.
\end{proof}

\begin{lemma}[Euler factors for supercuspidals of different ranks]
\label{rev-unequal-ranks}
Let \(\pi,\tau\) be supercuspidal of distinct ranks and let
\(\Sigma,\rho\) be irreducible Weil representations of the
corresponding ranks. The Euler factors of
\(\pi^\vee\times\tau\) and \(\Sigma^\vee\otimes\rho\), and those
of their duals, are one.
\end{lemma}
\begin{proof}
Frobenius acts invertibly on \(\Hom_{I_F}(\Sigma,\rho)\).
A nonzero eigenvector would intertwine \(\Sigma\) with an
unramified twist of \(\rho\), which irreducibility and the
dimension inequality exclude. This proves the Weil assertion.
The supercuspidal pair formula gives the same criterion on the automorphic side \cite{JPSS}. Replacing both representations by their contragredients preserves irreducibility and the dimension inequality, giving the dual assertion.
\end{proof}

\begin{lemma}[Passage from the central value to all spectral parameters and additive characters]
\label{rev-all-normalizations}
For a supercuspidal pair of distinct ranks, suppose its conductor,
determinant character and epsilon factor at $s=1/2$ for one
nontrivial additive character agree with the corresponding Weil data.
Then the local factors agree for every $s$ and every nontrivial
additive character. For a family of tests closed under contragredients,
the dual identities of \S\ref{subsec:intro-theorem} follow as well.
For a quartic supercuspidal it suffices to compare all characters
and all quadratic supercuspidals to obtain the identities for every
generic test of rank at most two.
\end{lemma}
\begin{proof}
The conductor fixes the exponent of $q^{-s}$ for the chosen
additive character. Lemma~\ref{lem:local-factor-covariance} then
gives the assertion for every $\psi_F^a$, $a\in F^\times$, and
Lemma~\ref{rev-unequal-ranks} gives the Euler factors.

Write $\rho=\rec_{r,F}(\tau)$. The functional equation dualizes
both members of a pair. To dualize the source alone, start with
the comparison at $\tau^\vee$, whose parameter is $\rho^\vee$.
Use $1-s$ and $\psi_F^{-1}$ and take reciprocals to obtain
\[
 \gamma(s,\pi^\vee\times\tau,\psi_F)
  =\gamma(s,\Sigma^\vee\otimes\rho,\psi_F).
\]
The same argument recovers the original identities from the dual ones.

A nonsupercuspidal generic test of rank two is a principal series
or a twist of Steinberg. Multiplicativity expresses its gamma factor
as a product of shifted character twists. The original and dual
Euler factors are one by the segment formula \cite{JPSS} and the
vanishing of inertia invariants in each Weil character twist.
The gamma comparison therefore gives the epsilon comparison.
\end{proof}

\subsubsection{Quadratic refinements over finite fields}

Let ${k_0}$ be a finite field of characteristic two, write $|{k_0}|={q_0}=2^{f_{\mathrm{res}}}$,
and let ${l_0}/{k_0}$ be its quadratic extension.  Fix a nontrivial additive
character $\Psi_{k_0}:{k_0}\longrightarrow\C^\times$.  There is a unique
$\alpha_{\Psi}\in {k_0}^\times$ such that
\[
 \Psi_{k_0}(s)=(-1)^{\Tr_{{k_0}/\mathbb F_2}(\alpha_{\Psi} s)}.
\]
We use the trace-compatible character
$\Psi_{l_0}(x)=\Psi_{k_0}(\Tr_{{l_0}/{k_0}}x)$ on ${l_0}$.
\begin{definition}[Quadratic refinement]
For $v_0\in {k_0}^\times$, a quadratic refinement with coefficient $v_0$
means a function $R:{k_0}\longrightarrow\C^\times$ satisfying
\begin{equation}
 R(0)=1,\qquad
 R(s)R(t)=R(s+t)\Psi_{k_0}(v_0st)
 \quad(s,t\in {k_0}).
 \label{eq:middle-refinement-law}
\end{equation}
In particular, $R(s)^2=\Psi_{k_0}(v_0s^2)$, so its values belong to
$\mu_4=\{1,-1,i,-i\}$.
\end{definition}

\begin{proposition}[Norm pullback of a quadratic refinement]
\label{prop:middle-norm-gauss}
Let $R$ satisfy \eqref{eq:middle-refinement-law}.  Define
\[
 \begin{gathered}
 \mathcal R_{\Nm}(x)=R(\Tr_{l_0/k_0}x)
                          \Psi_{k_0}(v_0\Nm_{l_0/k_0}x),\\
 \mathcal G(\mathcal R_{\Nm})=q_0^{-1}\sum_{x\in l_0}\mathcal R_{\Nm}(x),
 \qquad g(R)=q_0^{-1/2}\sum_{s\in k_0}R(s),\\
 \tau=(\alpha_{\Psi} v_0)^{-1/2}\in k_0^\times.
 \end{gathered}
\]
The square root is unique because ${k_0}$ is perfect.  Then
\begin{equation*}
 \begin{gathered}
 \mathcal R_{\Nm}(x)\mathcal R_{\Nm}(y)
   =\mathcal R_{\Nm}(x+y)\Psi_{l_0}(v_0xy),\\
 \mathcal G(\mathcal R_{\Nm})=-R(\tau)=-g(R)^2,
 \qquad R(\tau)^2=(-1)^{f_{\mathrm{res}}}.
 \end{gathered}
\end{equation*}
Thus $|\mathcal G(\mathcal R_{\Nm})|=1$.  The value is in $\{1,-1\}$ if ${f_{\mathrm{res}}}$ is even,
and in $\{i,-i\}$ if ${f_{\mathrm{res}}}$ is odd.  The polarization alone does not
determine its sign.
\end{proposition}

\begin{proof}
The norm identity
\[
 \Nm_{{l_0}/{k_0}}(x+y)-\Nm_{{l_0}/{k_0}}(x)
       -\Nm_{{l_0}/{k_0}}(y)=xy^{q_0}+x^{q_0}y
\]
and \eqref{eq:middle-refinement-law} give the polarization law for $\mathcal R_{\Nm}$, because
\[
 (x+x^{q_0})(y+y^{q_0})+(xy^{q_0}+x^{q_0}y)
       =xy+(xy)^{q_0}.
\]
Choose $\omega\in {l_0}$ with $\Tr_{{l_0}/{k_0}}\omega=1$, and set
${d_\omega}=\Nm_{{l_0}/{k_0}}\omega$.  The polynomial $X^2+X+{d_\omega}$ is
irreducible over ${k_0}$, and hence
$\Tr_{{k_0}/\mathbb F_2}({d_\omega})=1$.  Every $x\in {l_0}$ is uniquely
$s+t\omega$, with $s,t\in {k_0}$, and
\[
 \Tr_{{l_0}/{k_0}}(s+t\omega)=t,
 \qquad
 \Nm_{{l_0}/{k_0}}(s+t\omega)=s^2+st+d_\omega t^2.
\]
Put $b_\Psi=\alpha_{\Psi} v_0$.  Additive orthogonality gives
\begin{align*}
 \sum_{s\in {k_0}}\Psi_{k_0}\bigl(v_0(s^2+st)\bigr)
 &=\sum_{s\in {k_0}}
       (-1)^{\Tr_{{k_0}/\mathbb F_2}
                    ((b_\Psi^{1/2}+b_\Psi t)s)}\\
 &=\begin{cases}
       {q_0},&t=\tau,\\
       0,&t\ne\tau.
    \end{cases}
\end{align*}
Here $\Tr_{{k_0}/\mathbb F_2}(b_\Psi s^2)
=\Tr_{{k_0}/\mathbb F_2}(b_\Psi^{1/2}s)$.
The refinement law and the substitution $t=s+u$ also give
\[
 \left(\sum_{s\in k_0}R(s)\right)^2
 =\sum_{u\in k_0}R(u)
       \sum_{s\in k_0}\Psi_{k_0}\bigl(v_0(s^2+su)\bigr)
 =q_0R(\tau).
\]
Consequently,
\[
 \mathcal G(\mathcal R_{\Nm})=R(\tau)\Psi_{k_0}(v_0{d_\omega}\tau^2)
     =R(\tau)(-1)^{\Tr_{{k_0}/\mathbb F_2}({d_\omega})}
     =-R(\tau).
\]

Finally,
\[
 R(\tau)^2
 =(-1)^{\Tr_{{k_0}/\mathbb F_2}(\alpha_{\Psi} v_0\tau^2)}
 =(-1)^{\Tr_{{k_0}/\mathbb F_2}(1)}=(-1)^{f_{\mathrm{res}}}.
\]
If $R_1$ and $R_2$ have the same polarization, their quotient is
an additive character of ${k_0}$.  It is therefore
$s\mapsto\Psi_{k_0}(es)$ for a unique $e\in {k_0}$.  Replacing $R$ by
$R(s)\Psi_{k_0}(es)$ multiplies $\mathcal G(\mathcal R_{\Nm})$ by $\Psi_{k_0}(e\tau)$.
Both signs occur, since $\tau\ne0$.
\end{proof}

\begin{lemma}[Translation of the norm-pullback refinement]
\label{lem:middle-refinement-translation}
With the notation of Proposition~\ref{prop:middle-norm-gauss}, for
$b\in {l_0}$ put $\mathcal R_{\Nm,b}(x)=\mathcal R_{\Nm}(x)\Psi_{l_0}(v_0bx)$.  Then
\begin{equation*}
 \mathcal G(\mathcal R_{\Nm,b})=\frac{\mathcal G(\mathcal R_{\Nm})}{\mathcal R_{\Nm}(b)}.
\end{equation*}
If $b=\omega\tau$, where
$\Tr_{{l_0}/{k_0}}\omega=1$, then
\begin{equation*}
 \mathcal R_{\Nm}(b)=-R(\tau)=\mathcal G(\mathcal R_{\Nm}),\qquad \mathcal G(\mathcal R_{\Nm,b})=1.
\end{equation*}
\end{lemma}

\begin{proof}
The polarization identity gives
$\mathcal R_{\Nm}(x)\Psi_{l_0}(v_0bx)=\mathcal R_{\Nm}(x+b)/\mathcal R_{\Nm}(b)$; summing proves the translation formula for
$\mathcal G(\mathcal R_{\Nm,b})$.  For $b=\omega\tau$ and
${d_\omega}=\Nm_{{l_0}/{k_0}}\omega$,
\[
 \mathcal R_{\Nm}(b)=R(\tau)\Psi_{k_0}(v_0{d_\omega}\tau^2)=-R(\tau),
\]
because \(\alpha_\Psi v_0\tau^2=1\) and \(\Tr_{k_0/\mathbb F_2}(d_\omega)=1\), as computed in Proposition~\ref{prop:middle-norm-gauss}.
\end{proof}

\subsection{Inertia orbits and the inducing data}\label{rev-inertia}

\begin{proposition}
\label{prop:inertia}
Let $\Sigma$ be an irreducible smooth complex representation of $W_F$
of dimension $n$.  There is an integer $d\mid n$ and an irreducible
representation $\theta$ of $I_F$ such that
\begin{equation*}
 \Sigma|_{I_F}\simeq\bigoplus_{j=0}^{d-1}\theta^{\Phi_F^j},
 \qquad \dim\theta=n/d,
\end{equation*}
with pairwise inequivalent summands.  Write $d(\Sigma)=d$.  If $F_d/F$ is unramified of degree
$d$, then $\theta$ extends to an irreducible representation $\rho$ of
$W_{F_d}$ and
\begin{equation*}
 \Sigma\simeq\Ind_{W_{F_d}}^{W_F}\rho,
 \qquad
 \{z:\Sigma\otimes\unr_F(z)\simeq\Sigma\}=\{z:z^d=1\}.
\end{equation*}
\end{proposition}
\begin{proof}
The restriction to inertia is semisimple, since its image is finite.
Irreducibility makes the Frobenius action transitive on the inertia
isotypic components.  Let $d$ be their number.  The stabilizer of one
component is $W_{F_d}=\langle I_F,\Phi_F^d\rangle$.
An invertible operator intertwining $\theta$ with its conjugate by
$\Phi_F^d$ extends $\theta$ to this group: its quotient by inertia is
infinite cyclic, so there is no additional finite-order relation.

After this extension is chosen, the multiplicity space of $\theta$
is a representation of the cyclic quotient.  It is irreducible, since
otherwise its translates would produce a proper Weil subrepresentation
of $\Sigma$.  An invertible complex operator has an eigenvector, so an
irreducible representation of a cyclic group is one-dimensional.
This proves multiplicity one, the dimension formula, and induction.

An isomorphism after an unramified twist preserves each inertia
isotypic component.  On the chosen component it is scalar by Schur's
lemma.  The action of $\Phi_F^d$ is multiplied by $z^d$, so such an
isomorphism requires $z^d=1$.  Conversely this condition makes the
twisted inducing representation identical to $\rho$, and induction
gives the required isomorphism.
\end{proof}

\begin{lemma}[Euler factors in equal rank]\label{lem:equal-rank-cuspidal-euler}
Let an equal-rank supercuspidal correspondence commute with
contragredients and unramified twists. Then it preserves the Euler
factor of every supercuspidal pair, including its dual.
\end{lemma}
\begin{proof}
Write $S$ and $R$ for the parameters of $\pi$ and $\tau$.
On $(S\otimes R)^{I_F}=\Hom_{I_F}(S^\vee,R)$ the eigenspace of
$\Phi_F$ for $z$ identifies with
$\Hom_{W_F}(S^\vee\otimes\unr_F(z),R)$. Thus it is a line
precisely when $R\simeq S^\vee\otimes\unr_F(z)$ and is zero
otherwise. If one such $z$ exists, Proposition~\ref{prop:inertia}
makes the inertia intertwiner space $d(S)$-dimensional and gives
exactly $d(S)$ distinct such eigenvalues. If none exists, the
intertwiner space vanishes. The inverse of the Euler factor is
therefore the product of $1-zq^{-s}$ over these $z$. The same
product on the automorphic side runs over the $z$ such that
$\tau\simeq\pi^\vee\otimes(\unr_F(z)\circ\det)$
\cite[Proposition~8.1]{JPSS}. The assumed bijection identifies the two sets. Replacing
$(\pi,\tau,S,R)$ by $(\pi^\vee,\tau^\vee,S^\vee,R^\vee)$ gives the dual
Euler-factor identity.
\end{proof}

For rank four, the cases $d=1,2,4$ are disjoint and exhaustive.
The first means irreducible inertia; it does not mean that the parameter
cannot be induced from a ramified extension.  For $d=2$, the inducing
representation $\rho$ has dimension two and irreducible inertia.
For $d=4$, it is a Weil quasi-character of the unramified quartic field.
Via reciprocity we denote the corresponding multiplicative
quasi-character of that field by the same letter.

\subsubsection{Twist minima and relative breaks}

\begin{definition}[Scalar twist minimum]
For an irreducible Weil representation $\Sigma$, define
\begin{equation*}
 s_{\min}(\Sigma)
   =\min_{\chi:F^\times\to\C^\times}\Sw_F(\Sigma\otimes\chi),
\end{equation*}
where quasi-characters are regarded as Weil quasi-characters by
reciprocity.  The minimum exists because the Swan conductors are
nonnegative integers.  A minimizing twist need not be unique.
Twisting preserves $d(\Sigma)$, because its unramified self-twist
condition is unchanged.
\end{definition}

\begin{lemma}
\label{lem:unequal-breaks}
Suppose $V$ is an irreducible Weil representation with single positive
break $a$, and $\chi$ is a rank-one Weil quasi-character with break
$b\ne a$.  Then $V\otimes\chi$ has single break $\max(a,b)$.
\end{lemma}
\begin{proof}
For $a>b$, the quasi-character is trivial on the ramification groups
just below $a$, and the action there is that on $V$.  For $b>a$, the
representation $V$ is trivial on the groups just below $b$, while
$\chi$ acts nontrivially by scalars.  In both cases the tensor product
is trivial above the larger break and has no invariants immediately
below it.  Normality of the ramification groups makes invariant
subspaces of an irreducible Weil representation either zero or the
whole representation.  This proves the assertion.
\end{proof}

This lemma explains why lowering by a scalar twist is possible only
at equality of breaks.  At equality, it is the character on the
first nontrivial ramification quotient that decides cancellation.
Thus equal conductor alone is not a complete case specification.

\begin{proposition}[Unramified self-twists and the stratum of a supercuspidal representation]
\label{prop:quartic-automorphic-self-twists}
Let $t(\pi)$ be the number of unramified characters $\chi$ of $F^\times$
for which $\pi\otimes(\chi\circ\det)\simeq\pi$.
The quartic supercuspidals are the disjoint union of the strata
$t(\pi)=1,2,4$. At positive depth, if $E$ is the parameter field
of a maximal simple type of $\pi$, then $t(\pi)=4/e(E/F)$.
In particular $t(\pi)=1$ precisely when this field is totally
ramified of degree four. At depth zero $t(\pi)=4$.
\end{proposition}
\begin{proof}
Let $(J,\lambda)$ be a maximal simple type, with $J$ compact,
and let $(\mathbf J,\Lambda)$ be the extended type inducing $\pi$.
At positive depth put $E=F[\beta]$, and at depth zero put $E=F$.
By the intertwining and extension theorems for maximal simple
types \cite[Lemma~6.2.5 and Theorem~8.4.1]{BK},
\[
 I_{\GL_4(F)}(\lambda)=\mathbf J=E^\times J,\qquad
 \Lambda|_J=\lambda .
\]
At level zero these are the usual normalizer and the inflation
of a finite cuspidal type. An unramified twist is trivial on $J$.
If it fixes the compact induction, Mackey's formula provides
an intertwiner of the two extended types. Restriction to the
intersection of the compact subgroups places the intertwining
element in $\mathbf J$. Removing this inner conjugation leaves
an operator commuting with $\lambda$, hence a scalar. Thus the
twist must be trivial on $\mathbf J$, which is also sufficient.
For $x\in E^\times$, its determinant on the four-dimensional
space is $N_{E/F}(x)^{4/[E:F]}$. Consequently
\[
 v_F(\det\mathbf J)
 =\frac{4f(E/F)}{[E:F]}\Z=\frac{4}{e(E/F)}\Z .
\]
The annihilator of this subgroup has the asserted order. Since
$[E:F]\mid 4$, ramification index four forces a totally ramified
quartic. This also recovers the count in
\cite[Proposition~2.1]{BH05}.
\end{proof}

On the Weil side, a primitive parameter belongs to the stratum
$d(\Sigma)=1$: the induction in Proposition~\ref{prop:inertia}
would otherwise realize it over a proper unramified extension.

\subsubsection{Essentially tame parameters and admissible pairs}
\label{sec:essentially-tame}

\begin{definition}[Essentially tame Weil representation]
A Weil representation is called essentially tame if its restriction
to wild inertia is a sum of one-dimensional representations.
This definition concerns the dimensions of the wild constituents,
not the vanishing of the Swan conductor.
\end{definition}

\begin{proposition}
\label{prop:tame-split}
Let $p$ be the characteristic of the residue field. If $p\ne2$, every irreducible quartic Weil representation is
essentially tame.  If $p=2$, an irreducible quartic Weil
representation is essentially tame if and only if $d(\Sigma)=4$.
In residue characteristic two, each irreducible inertia constituent of a
quartic parameter remains irreducible on wild inertia.
\end{proposition}
\begin{proof}
Let $P$ be the finite image of wild inertia. Its irreducible
degrees are powers of $p$. Clifford theory makes the constituents
of $\Sigma|_P$ equidimensional, so their common dimension divides
four and is one if $p\ne2$.

Suppose $p=2$. For any irreducible representation $U$ of a
finite quotient of inertia, write $P$ for the image of wild
inertia in that quotient. Then $U|_P$ is a single tame orbit
with multiplicity one.
Indeed a constituent extends to its inertia stabilizer, whose
quotient by $P$ is cyclic. For a lift $g$ of a generator of
order $b$ in that quotient, Schur's lemma allows us to rescale
the intertwiner so that its $b$-th power is the action of $g^b$.
The remaining multiplicity representation is irreducible over the
cyclic quotient, hence one-dimensional.

The orbit has odd length. For an inertia constituent $U$ of
$\Sigma$ its length divides $\dim U=4/d(\Sigma)$ by
Proposition~\ref{prop:inertia}. Thus $U|_P$ is irreducible.
Its dimension is one exactly when $d(\Sigma)=4$, and $d(\Sigma)=1$
is precisely the totally wild quartic case.
\end{proof}

\begin{definition}[Admissible pair]
An admissible pair consists of a finite tamely ramified extension
$E/F$ and a quasi-character $\xi:E^\times\longrightarrow\C^\times$
such that $\xi$ does not factor through $\Nm_{E/E'}$ for any
$F\subseteq E'\subsetneq E$, and whenever $\xi|_{U_E^1}$ factors through
$\Nm_{E/E'}$ for an intermediate field $E'$, the extension $E/E'$
is unramified.  Two pairs \((E,\xi)\) and \((E',\xi')\) are isomorphic if an $F$-isomorphism \(\varphi:E\to E'\) satisfies \(\xi=\xi'\circ\varphi\).
\end{definition}

Bushnell--Henniart attach a supercuspidal representation $\pi_{\mathrm{BH}}(E,\xi)$ to such a pair.  The wild simple character is first extended to its Heisenberg representation, that extension is normalized by its finite $p$-power determinant, and the finite cuspidal factor is specified by the tame part of $\xi$.
Compact induction of the resulting extended maximal type is
$\pi_{\mathrm{BH}}(E,\xi)$.
The uniqueness and bijection assertions used here are
\cite[Section~2.3]{BH05}.

For \(p\ne2\) we use these parametrizations separately on the two
sides. To specify the correspondence one must still determine the
correction to the field character. In the regular case we do this on
the inducing field. For a repeated leading character the correction is
on the quadratic base of the inner type, as in
\eqref{eq:short-odd-ind}.

\subsubsection{Induction from an unramified extension}

Assume $p=2$ and let $F_d/F$ be the unramified extension of
degree $d=2$ or $4$. The algebraic induction map
$\operatorname{ind}^{\mathrm{alg}}_{F_d/F}$ of
\cite[Sections~5.6--5.8, equation~(5.8.2)]{BH14} sends
$\Gal(F_d/F)$-orbits of regular interior supercuspidal types over
$F_d$ to $\mathcal A_4^0(F)$. The interior representations have
rank $4/d$ and no nontrivial unramified self-twist. Regularity
means that their Galois orbit has length $d$. The type-theoretic
bijection identifies the image with the supercuspidals having
$d$ unramified self-twists.

For a maximal simple character $\theta$, its Heisenberg representation on $J_\theta^1$
is extended using the finite $2$-power determinant normalization.
The extension to $J_\theta$ is normalized at a fixed uniformizer
of $F$.  Interior lifting restricts the simple-character data to
the centralizer $\GL_{4/d}(F_d)$.  The tame quasi-character of
the interior type determines its finite cuspidal factor, and this
factor is combined with the normalized Heisenberg extension.
Compact induction of that extended type to $\GL_4(F)$ is
$\operatorname{ind}^{\mathrm{alg}}_{F_d/F}$.
The orbit bijection for these normalized extensions is given in \cite[\S5]{BH14}.

Define the unramified quasi-character
$\nu_d:F_d^\times\longrightarrow\C^\times$ by
\begin{equation*}
 \nu_2=1,\qquad \nu_4(T)=-1.
\end{equation*}
For an interior representation $\Pi$, put
\begin{equation}
 \pi=\operatorname{ind}^{\mathrm{alg}}_{F_d/F}\Pi,
 \qquad
 S(\pi)=\Ind_{W_{F_d}}^{W_F}
              (\nu_d\otimes\rec_{4/d,F_d}(\Pi)).
 \label{eq:algebraic-candidate}
\end{equation}

\begin{proposition}[The unramified candidate bijection]
\label{prop:unramified-candidate-bijection}
For $d=2$ and $d=4$, \eqref{eq:algebraic-candidate} is a
well-defined bijection between the automorphic and Weil strata
with $d$ unramified self-twists.
\end{proposition}
\begin{proof}
Write \(\Gamma=\Gal(F_d/F)\). We check the fields and the
multiplicity in \cite[(5.8.2)]{BH14}. Let \(P\) be a parameter
field of the upper endo-class, taking \(P=F\) at level zero.
Put \(f=f(P/F)\) and \(m=4/[P:F]\). The self-twist calculation
gives \(d=mf\). Since the ramification index is a power of two,
the maximal tame subextension of \(P/F\) is \(F_f/F\).
By \cite[(2.3.5) and \S2.4]{BH14}, the lifts to \(F_d\)
correspond to the \(f\) factors of \(F_d\otimes_F P\), indexed
by the embeddings of \(F_f\). Each factor is totally ramified of
degree \(4/d\) over \(F_d\), since unramified extension preserves
the Eisenstein polynomial over \(F_f\). Hence the interior
multiplicity is one. Its parameter field gives trivial unramified
stabilizer by the same determinant calculation in rank \(4/d\).
Conversely trivial unramified stabilizer forces that parameter
field to be totally ramified of full degree. Descending its
endo-class by \cite[(2.3.4)--(2.3.5)]{BH14} therefore gives
\(f\mid d\) and \([P:F]=f(4/d)\), since a component over \(F_d\)
has residue degree \(f/\gcd(f,d)\).
Thus the tame fields called \(E,E_0\) in \cite[\S5.8]{BH14}
are \(F_d,F_f\), and the group acting on a fixed interior
endo-class \(\Theta\) is its stabilizer
\(\Delta=\Gal(F_d/F_f)\) of order \(m\). If \(X_\Theta\)
denotes the allowed interior data there, then
\[
 \left(\coprod_{\Theta'\in\Gamma\Theta}X_{\Theta'}\right)/\Gamma
       = X_\Theta/\Delta .
\]
Indeed two elements in the chosen component can be conjugate only
under its stabilizer, and every orbit meets it. The full orbit has
length \([\Gamma:\Delta]\) times the length in the chosen component.
Taking the union over the orbits of endo-classes gives the full
Galois-orbit version of the algebraic construction.

Field transport of the lower-rank standard correspondence
follows by transporting each character-twisted functional equation
and applying its local uniqueness theorem. Character covariance
then preserves unramified stabilizers.

The type-theoretic orbit bijection identifies the automorphic
stratum with regular Galois orbits of interior representations
of rank $4/d$.  The lower-rank correspondence is equivariant
under Galois conjugation and quasi-character twists.  It therefore
preserves both orbit length and the absence of a nontrivial
unramified self-twist.  The character $\nu_d$ is Galois invariant,
so multiplication by it preserves those conditions.
Proposition~\ref{prop:inertia} now identifies the resulting
orbits with the irreducible quartic Weil representations in
this stratum.

Explicitly, choose an inertia constituent of a parameter in
that stratum.  Its stabilizer is $W_{F_d}$, and Clifford descent
recovers the interior Weil representation, up to the
Galois orbit.  Multiply it by $\nu_d^{-1}$, apply the inverse
lower-rank correspondence, and then apply algebraic induction
to the resulting interior type.  This is inverse to
\eqref{eq:algebraic-candidate}.  Every operation uses the Weil representation or extended type, so the inverse
recovers its uniformizer value as well as its inertia action.
\end{proof}

The determinant check retains the sign explicitly.  For
$r=4/d$ and an $r$-dimensional Weil representation $R$ of $F_d$,
\[
 \det\Ind_{W_{F_d}}^{W_F}R
 =\Delta_{F_d/F}^{r}\,(\det R)|_{F^\times},\qquad
 \Delta_{F_d/F}(T)=(-1)^{d-1}.
\]
For $d=2$ this sign has even exponent.  For $d=4$ it cancels
the value $\nu_4(T)=-1$.  In both cases the resulting
central quasi-character is the restriction of that of the interior
representation, as in the normalized algebraic induction.

The unramified quasi-characters $\nu_d$ are retained in all subsequent integrals.

\begin{lemma}[The omitted character of the norm-one torus]
\label{rev-omitted-weight}
Let \(C\) be cyclic of odd order \(q+1\), and let \(V\) be a
\(q\)-dimensional complex representation such that
\(\lvert\tr_V(c)\rvert=1\) for \(c\ne1\). Each
character occurs once except for one omitted character.
It equals \((\det V)^{-1}\).
\end{lemma}
\begin{proof}
If \(m_\chi\) are the multiplicities, orthogonality gives
\(\sum_\chi m_\chi^2=(q^2+q)/(q+1)=q=\sum_\chi m_\chi\).
Thus \(m_\chi\in\{0,1\}\). The product of all the characters of
\(C\) is trivial, by pairing inverses. Taking their product
over the characters present gives the determinant formula.
\end{proof}

\chapter{Local inputs and restriction of quadratic types}\label{ch:reductions}

We specify the lower-rank correspondences and the results on simple
types used in the construction. We first describe the role of admissible
pairs in odd residue characteristic. We then study the behaviour of
a quadratic type under tame extension in residue characteristic two.
In the latter calculation the value of the character on a uniformizer
is needed as well as its restriction to the units.

\section{The local inputs and the odd residue characteristic case}\runningguide{Part \thepart\quad\S\thesection\qquad The local inputs and the odd residue characteristic case}
\label{sec:inputs}
\subsection{Conventions on the local theorems}

We specify the representation-theoretic inputs and the comparisons
that remain to be proved. Arithmetic constants are those of
Lemma~\ref{lem:local-factor-covariance}.

\begin{enumerate}
\item In ranks one, two and three we use the standard correspondences
with geometric reciprocity. In rank two we use
\cite[\S33.4]{BHGL2} with two local arguments given below.
We need bijectivity, determinant, duality, transport by field
isomorphisms, scalar twisting and the standard $L$- and epsilon
factors of all character twists. We assume no general compatibility
with restriction.

\begin{lemma}[Pre-inductivity of normalized local constants]
For a finite separable extension \(K/F\) and a degree-\(d\)
representation \(V\) of \(W_K\), the central epsilon values satisfy
\[
 \frac{w_F(\Ind_{W_K}^{W_F}V,\psi_F)}
      {w_F(\Ind_{W_K}^{W_F}1,\psi_F)^d}
 =\frac{w_K(V,\psi_F\circ\Tr_{K/F})}
       {w_K(1,\psi_F\circ\Tr_{K/F})^d}.
\]
Thus the local arithmetic constants supply the pre-inductivity
used in the rank-two local-constant construction.
\end{lemma}

\begin{proof}
Apply Lemma~\ref{lem:local-factor-covariance} to \(V\) and to
\(d\) copies of the trivial line. The powers of \(\lambda_{K/F}(\psi_F)\)
cancel for every \(s\), giving the displayed formula at \(s=1/2\).
For a finite Galois extension \(L/F\), assign to each subgroup
\(H=\Gal(L/E)\) and each virtual representation \(X\) of \(H\)
the function \(\eps(s,X,\psi_F\circ\Tr_{E/F})\), inflating to \(W_E\)
and interpreting differences as quotients. This is multiplicative
on sums. For \(H\subset J\) and \(\dim X=0\) the same cancellation,
now over \(L^J\), gives invariance under induction from \(H\) to \(J\).
Its restriction to characters is Tate's constant. This proves
the pre-inductivity of \cite[\S\S30.1--30.2]{BHGL2} for every
nontrivial \(\psi_F\) and the full function of \(s\).
Thus \cite{Langlands,UedaFML,UedaSML} replaces the global argument
in \cite[\S\S30.7--30.9]{BHGL2}. Uniqueness and the passage to Weil
representations by unramified twists are local
\cite[\S\S29.4, 30.3--30.6]{BHGL2}.
\end{proof}

\emph{The dyadic character sum.}
There is a second use of global fields in the proof of
\cite[\S48.5, pp.~302--304]{BHGL2}. We give a local proof of
that lemma. Suppose the residue characteristic is two, \(\chi\)
has conductor exponent \(a\ge2\), and
\(\chi(1+x)=\psi(\delta x)\) for \(x\in\pp_F^{a-1}\). We claim
that \(\chi(\delta)\eps(1/2,\chi,\psi)\) is a root of unity of
\(2\)-power order. Scaling \(\psi\) by \(t\) replaces \(\delta\)
by \(t^{-1}\delta\) and leaves this product unchanged. Take
\(\psi\) of conductor ideal \(\pp_F\).

Put \(r=\lceil a/2\rceil\), \(b=a-r\).
On \(U_F^r/U_F^a\) the map \(1+x\mapsto x\) is additive, so
additive duality gives \(c\) with
\(\chi(1+x)=\psi(cx)\) for \(x\in\pp_F^r\).
On the last nontrivial layer this gives
\(v_F(c)=1-a\) and \(c/\delta\in U_F^1\).
In Tate's sum \cite[(23.6.1)--(23.6.2)]{BHGL2}, averaging
\(\chi(u)^{-1}\psi(cu)\) over \(u\mapsto u(1+x)\),
\(x\in\pp_F^r/\pp_F^a\), inserts the average of
\(\psi(c(u-1)x)\). It is the indicator of \(U_F^b\). Hence
\[
 \chi(c)\eps(1/2,\chi,\psi)
 =\psi(c)\,q^{-(r-b)/2}
   \sum_{u\in U_F^b/U_F^r}\chi(u)^{-1}\psi(c(u-1)).
\]
Both \(\psi(c)\) and \(\chi(c/\delta)\) have \(2\)-power order.
For \(r=b\) the sum is one. Otherwise \(r=b+1\), and
\(u=1+\varpi^b x\) identifies the quotient with the residue
field \(k\). The summand \(Q(x)\) satisfies
\[
 Q(x+y)=Q(x)Q(y)B(x,y),\qquad
 B(x,y)=\psi(c\varpi^{2b}xy),
\]
where lifts of \(x,y\) may be chosen arbitrarily.
Since \(v_F(c)=-2b\), \(B\) is a nondegenerate symmetric
bicharacter with values in \(\{\pm1\}\).
Thus \(Q(x)^2=B(x,x)\) is a character, say \(B(x,z)\).
For \(G=q^{-1/2}\sum_x Q(x)\), orthogonality gives
\( |G|^2=q^{-1}\sum_{h,x}Q(h)B(h,x)=1\).
Also \(\overline{Q(x)}=Q(x)B(x,z)=Q(x+z)/Q(z)\), so
\(G^2=Q(z)\) and \(G^8=1\). This proves the claim in mixed and
equal characteristic.

\emph{The determinant congruence.}
Here is a direct deduction of \cite[\S48.4]{BHGL2} for the
dyadic two-dimensional representations \(R\) irreducible on
wild inertia. These include the totally ramified inputs of
\S\S50--51, since reducible wild restriction would give two
inertia lines exchanged by Frobenius. Indeed tame inertia of
odd order preserves distinct wild lines, and for scalar wild
action the inertia image is abelian. In either case the two
lines would give an unramified quadratic self-twist.
Write \(w_F(R)=\eps(1/2,R,\psi_F)\). For tame \(\nu\) let
\(c_R\) be the class modulo \(U_F^1\) defined by
\(w_F(R\nu)/w_F(R)=\nu(c_R)^{-1}\)
\cite[\S48.1]{BHGL2}. We prove
\[
 Z_F(R)=w_F(R)^2\det R(c_R)\ \in\ \mu_{2^\infty}.
\]
Changing the representative multiplies this expression by a
root of \(2\)-power order.

If \(R=\Ind_{D/F}\xi\), then \(D/F\) is ramified quadratic and
\(\xi\) is wild, since otherwise restriction to wild inertia
is reducible. Use \(\delta\) from the dyadic sum over \(D\) with
\(\psi_D=\psi_F\circ\Tr_{D/F}\), allowing its actual conductor.
Tame twists of the Tate sum give \(c_R=N_{D/F}\delta\).
The nontrivial conjugation \(\sigma\) acts trivially on each
valuation grade, so \(\sigma(\delta)/\delta\in U_D^1\).
Now \(\det R=\kappa_{D/F}\xi|_{F^\times}\),
\(w_F(R)=\lambda_{D/F}(\psi_F)w_D(\xi)\) and
\(\lambda_{D/F}(\psi_F)^4=1\). The claim follows from
\(\xi(\delta)w_D(\xi)\in\mu_{2^\infty}\).

For primitive \(R\) take a tame cubic \(K/F\) making \(R_K\)
imprimitive \cite[\S42.2]{BHGL2}. It is still irreducible on
wild inertia. By \cite[\S\S48.1--48.3]{BHGL2} one may use
the same \(c_R\) over \(K\), and \(w_K(R_K)=\pm w_F(R)^3\),
since the squared induction constant and the permutation
determinant are signs. Thus \(Z_F(R)^3=Z_K(R_K)\in\mu_{2^\infty}\).

To remove the cube, twist \(R\) by a tame character making
\(\det R\) trivial on a uniformizer and on the odd-order roots
of unity. Squaring is bijective on the residue characters and
the unramified value can be chosen freely. This leaves \(c_R\)
and \(Z_F(R)\) unchanged. After normalization the determinant
has finite \(2\)-power image. The projective image is \(A_4\)
or \(S_4\) \cite[\S42.3]{BHGL2}. The scalar kernel in the image
of \(R\) is finite since a scalar squares to its determinant.
For every \(g\), including a Frobenius lift, projective order
dividing four gives \(R(g)^4\) scalar, hence eigenvalues of
\(2\)-power order. In projective order three the eigenvalue
ratio is a primitive cube root, so
\((\tr R(g))^2=\det R(g)\). Thus the character takes values
in \(\mathcal B=\mathbf Q(\mu_{2^\infty})\).
This conclusion also holds for normalized imprimitive inputs:
\(\xi\) has \(2\)-power values on \(F^\times U_D^1\), a subgroup
of index two in \(D^\times\).

For any finite-image representation \(X\) with character in
\(\mathcal B\) one has \(w_F(X)\in\mathcal B\).
Indeed on a finite Galois quotient the values are algebraic
by Brauer induction and the rank-one formulas. Every automorphism
of \(\overline{\mathbf Q}\) fixing \(\mathcal B\) fixes all
trace additive characters, whose values have \(2\)-power order,
and the square roots of all residue cardinalities, since
\(\sqrt2\in\mathcal B\). Thus it carries each central Tate
constant to that of the conjugate character. Uniqueness of the
induction constant \cite[\S30.1, Lemma~1]{BHGL2} gives the
same equivariance for \(X\), whose character is fixed.
Consequently \(Z_F(R)\in\mathcal B\). This field has no primitive
cube root of unity, proving the congruence.

In \cite[\S50.4]{BHGL2} this congruence resolves the cubic
ambiguity. In \S50.5 it applies also to the twisted Weil
representation, and the compact calculation uses the dyadic
sum directly for a twisting character of positive level
\(\ell\), hence conductor exponent \(\ell+1\ge2\).
In each case equality of cubes and a quotient of
\(2\)-power order give equality. The same argument applies in
\S51.2 for a cyclic cubic extension on which the wildly ramified
quadratic parameter becomes imprimitive. The level-one additive
character used in these computations retains conductor ideal
\(\pp_K\) after trace to a tame extension \(K/F\), by the tame
different. Equality for every additive character follows from
the central character identity and covariance.

For odd residue characteristic the standard comparison is
\cite[\S34.4]{BHGL2}. In residue characteristic two the
imprimitive case is \S44.1, existence for primitive parameters
is proved in \S\S50.2--50.6, and bijectivity in \S\S51.1--52.7.
In particular the orbit count in \S52.4 uses restriction of
Weil representations and lifting of types separately. It does
not use the general compatibility discussed in \S52.9.
For rank-two supercuspidals the standard Euler factors are one. Uniqueness
for all character twists gives twist compatibility and transport
by field isomorphisms, and the two functional equations give the
same characterization for the contragredients.

For rank three we use \cite{UedaGL3}
with the same standard compatibilities over each field needed here.
For the direct comparisons, Theorem~4.2 of \cite{UedaGL3}
supplies the local tame
construction for \(p\ne3\), including the unramified and totally
ramified cases. In residue characteristic three we use the
unramified construction of Theorem~7.1 and the ramified
construction and exhaustion of \cite[Theorem~17.1]{UedaGL3},
with every character translate. In the totally tame cubic case the correction is
\(\Delta_{E/F}\circ N_{E/F}\), with uniformizer value \(1\)
for \(q\equiv1\bmod3\) and \(-1\) for \(q\equiv-1\bmod3\)
\cite[\S\S5.23--5.24 and Appendix~5]{Hen83}.

For residue characteristic two the character-twist calculation is
also recalled in Lemma~\ref{lem:cubic-standard-input}.
Neither standard comparison prescribes the individual factors of
a pair with a supercuspidal test of rank two.

\item We use \cite{BK} for simple characters, intertwining, the
classification by extended maximal simple types and their conjugacy.
Proposition~\ref{prop:quartic-automorphic-self-twists}
derives the torsion number from this intertwining calculation. For admissible pairs the input is
\cite[Theorem~2.3, Proposition~2.4(2)--(3), Appendix~A.3]{BH05} for the two local
parametrizations. No arithmetic comparison between them is included
in this input. In particular the correction in the ramified
quadratic row will be fixed by a signed shell, and inversion
will use the full oriented summand.
The unramified correction in degree four takes \(T\) to \(-1\).

\item For $p=2$, $d=2,4$, we use the algebraic construction of
\cite[\S5.6--5.8, (5.8.2)]{BH14} on full orbits of interior rank
$4/d$ with torsion number one. More precisely, (2.3.1)--(2.3.3)
give the interior simple character, (3.1.1) and (3.5.1) give
the action on the tame labels, and \S5.5 and \S5.6, Lemmas 2
and 3, fix the reference extensions. Their trace identity (5.6.1)
and (5.7.1), (5.8.3) are used on the field elements of the type.
These give the orbit map and the normalization on the compact
side. The compatibility with the arithmetic factors for an
interior representation of rank two is proved below.

\item We use the normalized truncation distance in the notation of
\cite[(5.1.1)]{BH17}. The general conductor formula there,
(5.4.1), is a reformulation of \cite[Theorem~6.5]{BHK98}.
For the pairs used here \S\ref{sec:normal} proves independence of
the truncation distance by transfer of simple characters and
computes the conductors directly from the covers of
\cite[\S\S7--8]{BKSem}. Lemma~\ref{lem:direct-jpss} and the
calculations following it give the two radical volumes and the
quadratic self-pair in Rankin--Selberg normalization. These
calculations apply in both characteristics, including when the
conductor determines an annulus of integration.
Lemma~\ref{lem:local-transfer-quartic-quadratic} gives the signed
comparison in characteristic two. We do not use a comparison between the ramification
of a given rank-four Weil representation and the endo-class of
a previously assigned partner. For the cubic and quadratic pair we use the distance
on the last nontrivial character grade
in Proposition~\ref{prop:cubic-quadratic-conductors}.
\item Only for $\operatorname{char}F=2$ do we use the orthogonal
epsilon identity of Lemma~\ref{lem:loc-orthogonal}. For the application in
Proposition~\ref{prop:inverse-central-phase}, subtract four
trivial lines from the orthogonal tensor of two degree-two
parameters with inverse determinants. The resulting virtual
representation has degree zero and trivial determinant.
For $F/\mathbf Q_2$ we compute the signs separately.
\end{enumerate}

Our use of local factors on the linear group is through the
standard and Rankin--Selberg functional equations and their
multiplicativity \cite{JPSS}. On the Weil side the induction law
uses the trace lift of the additive character. The absolute
constant for an induced line includes the permutation constant.
In particular for a quadratic extension the square of the
permutation constant is the quadratic discriminant character at
$-1$. Retaining the trace additive character before rescaling
avoids an extra determinant in this identity.

\subsection{Orthogonal signs and tame descent}\label{loc:tame-descent}

\begin{lemma}\label{lem:loc-orthogonal}
In characteristic two an orthogonal virtual Frobenius-semisimple
Weil representation of finite inertia image and determinant one
has central local constant one for self-dual measure.
\end{lemma}
\begin{proof}
Subtract trivial lines to reach dimension zero. Hyperbolic
pairs \(W+W^\vee\) contribute \(\det W(-1)=1\). Remove
them with their trivial dimension corrections. This includes
the symplectic constituents, whose multiplicities are even.
The remaining orthogonal irreducibles have finite image. Indeed
a power of Frobenius centralizes inertia and hence is scalar,
and the pairing forces its square to be one. They have real
forms on this finite quotient. Real Brauer induction
\cite[Proposition~2.5]{DeligneSign} now leaves, besides
hyperbolic terms, inductions from dihedral quotients of
subgroups. These terms are induced from \(\chi-1\) on \(L\),
where \(L/K\) is separable quadratic. Transfer to the rotation
subgroup is trivial, since reflections square to one and invert
rotations. Thus \(\chi|_{K^\times}=1\).

Induction in dimension zero reduces each quotient to Tate's
factors on \(L\) with the trace character. We give the line
calculation of \cite[\S3.2]{DeligneSign} in this characteristic.
Use a basis \(1,\delta\) with \(\Tr_{L/K}\delta=1\).
The trace pairing has determinant \(-1\), so the product of
two self-dual measures on \(K\) is self-dual on \(L\).
For \(I_f(x)=\int_K f(tx)\,dt\), Fourier inversion in the
second coordinate gives
\[
 I_{\widehat f}(1)=I_f(1),\qquad
 I_{\widehat f}(x)=|x|_L^{-1}I_f(x^{-1}) .
\]
The second equality follows by applying the first to
\(f(x^{-1}\,\cdot\,)\). Up to a common measure constant the
central Tate integral is the integral of
\(\chi(x)|x|_L^{1/2} I_f(x)\) on \(L^\times/K^\times\).
Inversion there identifies it with the integral for
\(\widehat f,\chi^{-1}\). The Euler factors coincide since
\(\chi^{-1}\) is conjugate to \(\chi\). This proves the claim
also for the trivial line.
\end{proof}

For the central constants constructed with the First and Second
Main Lemmas we use the two local twisting identities of
\cite[Theorems~4.2 and 4.9]{DeligneHenniart}.
Write \(\alpha(V)\) for the smallest break of a virtual Weil
representation \(V\) without tame constituents and \(\beta(W)\)
for the largest break of \(W\), with break zero for tame terms.
If \(\dim W=0\) and \(\beta(W)<\alpha(V)\), then
\[
 \varepsilon_F(VW,\psi_F)/\det W(\gamma_V)\in\mu_{p^\infty},
\]
where \(\gamma_V\) is the inverse evaluation point in the twisting
formula. If \(\dim W_i=0\) and \(\beta(W_i)<\alpha(V)\) for each
\(i\), and if \(\sum_i(\alpha(V)-\beta(W_i))>\alpha(V)\), then
\[
 \varepsilon_F\bigl(V\prod_iW_i,\psi_F\bigr)=1.
\]
For the exact determinant evaluation we use
\cite[Theorem~4.6]{DeligneHenniart}, which gives
\(\varepsilon_F(VW,\psi_F)=\det W(\gamma_V)\) for
\(\beta(W)<\alpha(V)/2\), with the evaluation point refined
to the precision of that theorem. All these bounds are strict.

\begin{lemma}\label{lem:loc-signed-descent}
Let \(E/F\) be a finite tamely ramified separable extension, of degree \(d\), and use \(\psi_E=\psi_F\circ\Tr_{E/F}\). Suppose \(V\) has no tame constituent, \(\dim W=0\), and \(\beta(W)<\alpha(V)\). Then

\begin{equation}\label{eq:calculation-340}
\varepsilon_E(V_EW_E,\psi_E)
       =\varepsilon_F(VW,\psi_F)^d.
\end{equation}

If \(d\) is prime to \(p\), \(\det W\) has finite \(p\)-power order, and a native calculation gives a number \(A\in\mu_{p^\infty}\) satisfying
\[
             A^d=\varepsilon_E(V_EW_E,\psi_E),
\]
then
\begin{equation}\label{eq:calculation-341}
A=\varepsilon_F(VW,\psi_F).
\end{equation}

\end{lemma}
\begin{proof}
We first derive the three twisting identities above from Tate
integration and induction in dimension zero. This also fixes the
choice of inverse in the evaluation point. All restrictions use the
trace pullback of the additive character.

\proofstep{1}{Reduction to lines}
Work one irreducible summand of \(V\) at a time, of break \(h>0\).
For a finite Galois quotient \(G\), a subgroup \(H\) with field
\(L\), and upper index \(v\ge0\), write
\(H^{p_L(v)}=H\cap G^v\). At common lower index \(x\), the slope
of \(p_L\) is \([G_0:G_xH_0]\), by lower numbering for subgroups.
Thus \(p_L\) is convex and \(p_L(0)=0\). The slope is \(e(L/F)\)
once \(G_x\subset H\).

A virtual representation of dimension zero with breaks at most \(j\)
is a sum with integral coefficients of
\(\Ind_{W_L}^{W_F}(\nu-1)\). Here \(L\) and the finite part of the
line \(\nu\) come from a quotient with no break above \(j\).
In fact for a finite quotient multiply the virtual representation by
a Brauer expression of the trivial character from elementary subgroups,
and use the projection formula. On an elementary group \(B\) apply
Brauer induction again and subtract degrees. Besides induced line
differences it remains to treat \(\Ind_A^B1-[B:A]1_B\).
Since \(B\) is nilpotent, pass along a subnormal chain of prime
indices from \(A\) to \(B\). At each step the regular character of
the cyclic quotient minus its degree is a sum of line differences.
Transitivity proves the claim. In general write each irreducible as
a finite one times an unramified line, as in
Lemma~\ref{lem:local-factor-covariance}. Subtract its degree before
twisting and add the corresponding multiple of the unramified line
minus one. The projection formula and
\((\nu-1)\rho=(\nu\rho-1)-(\rho-1)\)
give the same assertion allowing unramified twists upstairs.

Take the joint quotient for the finite parts of \(V\) and the
perturbations of breaks \(j_i<h\). Its last group \(A=G^h\) is
abelian. The finite part of \(V\) is an integral virtual sum of inductions
from subgroups containing \(A\), of lines nontrivial on \(A\).
Indeed take a weight \(\lambda\ne1\) of \(A\) and induce its weight
space from its stabilizer. Modulo \(\ker\lambda\) the image \(Z\)
of \(A\) is central. Project a Brauer expression of the weight space
onto that central character. In an induction from \(D\), first
induce to \(DZ\). Of the extensions of the inducing line only the
one with the specified restriction to \(Z\) survives, if it exists.
Inflate and restore the unramified twist. In particular over each
inducing field \(L\) the line has break \(p_L(h)\).

\proofstep{2}{Several perturbations}
Expand all factors by Step~1. By the tensor product formula for
induction, each term is induced from an intersection of conjugate
subgroups. This intersection still contains \(A\), since every
perturbation came from a quotient killing \(A\). On its field \(L\)
the term is
\(\theta\prod_{i=1}^n(\nu_i-1)\), with
\[
 R=\Sw\theta=p_L(h),\qquad
 \Sw\nu_i\le J_i=\lfloor p_L(j_i)\rfloor,\qquad
 \sum_i(R-J_i)>R .
\]
Indeed \(J_i/R\le j_i/h\) by convexity and the asserted gap
condition at \(\alpha(V)\) persists at \(h\ge\alpha(V)\).
Here \(n\ge2\). Induction contributes no constant by
Lemma~\ref{lem:local-factor-covariance}.

Let \(\pp^b\) be the additive annihilator of the integer ring of
\(L\). Put \(l=\lceil R/2\rceil,\ t=R+1-l\). Choose the Tate
coefficient \(c\) of \(\theta\) on \(U^t\), of valuation \(b-R-1\).
Choose coefficients \(d_i\) of \(\nu_i\) already on \(U^l\), with
\(v_L(d_i)\ge b-J_i-1\), by additive duality since \(2l>J_i\).
At a subset \(I\) put \(c_I=c+\sum_{i\in I}d_i\) and
\(\nu_I=\prod_{i\in I}\nu_i\). Averaging over \(U^t\) restricts the
Tate variable to \(c_I U^l\). The dependence on \(I\) is exactly
\[
              (\theta\nu_I)(c_I)^{-1}\psi_L(c_I).
\]
Indeed at \(c_I(1+y)\) the direction characters on \(1+y\)
cancel the added linear phase. The entire middle integral and all
absolute values are common. In the alternating product the additive
phase cancels. For the fixed character the product of the units
\(c_I/c\) with alternating exponents differs from one by a multiple
of \(\prod_i(d_i/c)\), since setting any increment to zero gives
one in the formal power series. Its depth exceeds \(R\). For
\(\nu_i\) use the face containing \(i\), based at \(c+d_i\).
The depth is at least \(\sum_{k\ne i}(R-J_k)>J_i\).
This proves the several-perturbation identity.

\proofstep{3}{The strict half range}
For each line \(\theta\) over \(L\) in the expansion of \(V\) in Step~1, the
restriction of \(W\) has breaks bounded by some \(a<R/2\), by
convexity. Apply the dimension-zero reduction over \(L\).
For a term induced from \(M/L\), let \(p_M\) denote the index
change relative to \(L\), and \(e=e(M/L)\). The line
\(\theta_M=\theta\circ N_{M/L}\) has break \(H=p_M(R)\), since
the quotient defining \(M\) has no break above \(a\).
The perturbing line \(\nu\) has break at most
\(J=\lfloor p_M(a)\rfloor<H/2\). Thus
\[
          H-J=\lceil e(R-a)\rceil .
\]
For \(y\in\pp_M^{H-J}\), the trace has \(L\)-valuation \(>R/2\)
and each higher term of \(N_{M/L}(1+y)\) has valuation \(>R\),
by taking products of conjugates. Hence
\(\theta_M(1+y)=\psi_M(cy)\) with the very same \(c\) as in Step~2.
Averaging now restricts both Tate integrals to \(cU_M^{J+1}\),
since \(H-J>J\). Their quotient is \(\nu(c)^{-1}\).
Transfer identifies this with the determinant of
\(\Ind_{W_M}^{W_L}(\nu-1)\) at \(c^{-1}\).
Consequently the product of \(N_{L/F}(c^{-1})\) with the
induction multiplicities gives a single \(\gamma_V\) for all
\(W\) in the strict half range. For virtual \(V\) multiply with
the signed multiplicities of its constituents.

\proofstep{4}{The remaining roots of unity}
First suppose \(\det W\) has finite \(p\)-power order. Take a finite
quotient \(G\) for the finite parts of \(W\) alone, of breaks
at most \(j=\beta(W)\). For any prime \(\ell\ne p\) let \(L\) be
the field fixed by a Sylow \(\ell\)-subgroup, \(P\) the permutation
representation and \(b_0=\dim P\). Use tildes for restriction to \(W_L\).
Then \(\widetilde W\) is tame, since
wild inertia has trivial image in that subgroup. The constituents
of \(\widetilde V\) still have positive breaks, since \(j<\alpha(V)\).
For \(i\ge1\) induction gives
\[
 \varepsilon_F(VWP^i)=
 \varepsilon_L(\widetilde V\,\widetilde W\,\widetilde P^{\,i-1}) .
\]
The restricted permutation factor is also tame. Its product with
\(\widetilde W\) has dimension zero and determinant of \(p\)-power
order, so the right side has \(p\)-power order by Step~3.
For \(N\) large, Step~2 gives
\(\varepsilon_F(VW(P-b_0)^N)=1\), since all \(N+1\) gaps are
at least \(\alpha(V)-j>0\). Expanding shows that
\(\varepsilon_F(VW)^{b_0^N}\) has \(p\)-power order. Since
\(\ell\nmid b_0\) and \(\ell\ne p\) was arbitrary, the assertion
follows. For general \(W\) choose a tame line \(\nu\) agreeing with
\(\det W\) on a uniformizer and the residue units. Apply this result
to \(W-(\nu-1)\) and Step~3 to \(\nu-1\). The remaining determinant
on \(\gamma_V\) has \(p\)-power order as well.

\proofstep{5}{Tame descent}
Put \(P=\Ind_{W_E}^{W_F}1\) and \(\Omega=P-d\). The virtual representation \(\Omega\) has dimension zero and is tame. The two gaps for \(W,\Omega\) have sum
\[
        (\alpha(V)-\beta(W))+\alpha(V)>\alpha(V).
\]
Thus \(\varepsilon_F(VW\Omega)=1\). The projection formula gives
\[
       \Ind_{W_E}^{W_F}(V_EW_E)
                         =VW P=dVW+VW\Omega.
\]
Induction in dimension zero proves \eqref{eq:calculation-340}; there is no permutation constant because \(\dim(V_EW_E)=0\). The first displayed twisting identity and the hypothesis on \(\det W\) show that \(\varepsilon_F(VW)\) is itself of \(p\)-power order. Exponentiation by \(d\) is injective on \(\mu_{p^\infty}\), proving \eqref{eq:calculation-341}. This proof also covers nonnormal tame extensions. \end{proof}

\begin{lemma}[Normalizing a quadratic test for odd descent]
For a dyadic quadratic test \(T\) there is a tame character
\(\eta\), possibly with an unramified part, such that
\(\det(T\eta)\) has finite two-power order. Put \(V'=V\eta^{-1}\).
Suppose \(V\) has no tame constituent and
\(\beta(T-2)<\alpha(V)\). If the native relative factor with
source \(V'\) has two-power order and its \(d\)-th power agrees
with the relative factor over a tame extension of odd degree \(d\),
then it gives the individual relative factor over \(F\).
\end{lemma}

\begin{proof}
The square map on the residue-character group is bijective.
Cancel the residue part of \(\det T\) by a square and choose
an unramified square root to cancel its value at a uniformizer.
The remaining character has finite two-power order since the
principal units form a pro-\(2\) group. Twisting by \(\eta\)
preserves all positive breaks. For \(W=T\eta-2\) we therefore
have \(\beta(W)<\alpha(V')\), and
\[
 \varepsilon_F(V'W)
   =\frac{\varepsilon_F(VT)}{\varepsilon_F(V')^2}.
\]
Apply Lemma~\ref{lem:loc-signed-descent} to \(V',W\).
The two-power condition on the native quotient excludes a
nontrivial \(d\)-th root of unity in the comparison.
Multiplication by the already matched standard factor
\(\varepsilon_F(V')^2\) restores the absolute pair factor.
\end{proof}

\subsection{Admissible pairs in degree four}
\label{sec:oddres}

\begin{proposition}\label{prop:oddres}
Suppose that \(p\) is odd. The constructions of
\S\ref{sec:oddlocal}, with the correcting characters determined there
and in \S\S\ref{app:B1}--\ref{app:B2}, give the supercuspidal
bijection and both individual comparisons of Theorem~\ref{thm:main}.
\end{proposition}
\begin{proof}
By Proposition~\ref{prop:tame-split} the wild constituents are
one-dimensional. On the linear side each parameter field has degree
dividing four, hence ramification index prime to \(p\). Thus the two
admissible-pair parametrizations exhaust their respective sides.
The matching and both inverse identities are Theorem~\ref{thm:oddnative}
below. Its proof starts with the separate parametrizations and the
local functional equations, independently of the present proposition.
\end{proof}

\subsection{The normalization of the conductor}\label{sec:normal}
The numerical part of the type calculation can be compared directly
with the Rankin--Selberg functional equation. The following proof
works in both characteristics. We distinguish this assertion about
exponents from the signed comparison that follows it.

\noindent\emph{Character tests.}
We first compare the local Godement--Jacquet and rank-one
Rankin--Selberg normalizations. Absorb the character in a
supercuspidal \(\pi\) of rank \(n\ge2\) and use \(\psi\) of
conductor ideal \(\OO_F\), with self-dual coordinates.
Write \(W(g)=\lambda(\pi(g)v)\) with \(W(1)\ne0\) and
\(N_n\) for the upper unitriangular group. Take the test
function of integral one constant on
\(I+\pp^a M_n(\OO_F)\) and zero elsewhere. In \cite{GJ}
use \(dg=|\det g|^{-n}d_{\rm add}g\). We may use \(W\) in
these integrals by averaging \(\lambda\) over this subgroup
to give a smooth functional, since the test and its Fourier
transform are bi-invariant there. The direct value is \(W(1)\)
for large \(a\). The dual value is
\[
 \int_G W(h^{-1})\psi(\tr h)
       {\bf1}_{\pp^{-a}M_n(\OO_F)}(h)
       |\det h|^{(n+1)/2-s}\,dh,\qquad G=\GL_n(F).
\]
On a fixed determinant shell the support modulo right \(N_n\)
is compact by supercuspidality. Insert a compact locally constant
weight \(b\) with integral one on each such fiber, writing
\(h=H(I+U)\), \(U\) strictly upper triangular, and integrating
\(b(H)\,dH\,dU\). The phase in \(U\) is
\[
       \psi\left(\sum_{i<j}(H_{ji}-\delta_{j,i+1})U_{ij}\right).
\]
For large \(a\) the cutoff is \(HU\in\pp^{-a}M_n(\OO_F)\).
It is constant as a lattice in \(U\) when \(H\) varies in
\(\GL_n(\OO_F)H_0\) for fixed \(H_0\). Partition the compact lift
accordingly. Fourier inversion in these additive coordinates
then sets \(H_{ji}=\delta_{j,i+1}\) for \(i<j\), with density
one in the additive matrix measure. This stabilizes because
the test on each piece is locally constant with compact support.

On this slice write
\[
 H=\begin{pmatrix}x&z\\I_{n-1}&0\end{pmatrix}u,
 \qquad x\in F^{1\times(n-1)},\quad z\in F^\times,
 \quad u\in N_n .
\]
The lower rows give the entries of \(u\), and the top row
changes by a matrix of determinant one. The phases from \(u\)
cancel, so integrating \(b\) on this fiber gives one. Set
\(y=z^{-1},\ V=-x,\ d^\times y=|y|^{-1}dy\). Since the
remaining power in additive measure is \(|z|^{(1-n)/2-s}\),
the result is
\[
 \int W\left(\begin{pmatrix}0&I_{n-1}\\y&yV\end{pmatrix}\right)
      \psi(-V_1)|y|^{s+(n-3)/2}\,dV\,d^\times y .
\]
This is precisely the dual of \cite[(2.7.2)]{JPSS} for the
trivial rank-one test and \(j=0\), after translating \(W\)
on the right by \(1+tE_{12}\) and integrating against
\(\psi(-t)\,dt\) on increasing balls. Indeed the direct
phase \(\psi((y-1)t)\) sets \(y=1\), giving \(W(1)\).
On the dual side inverse transpose and reversal invert the
scalar, the translation supplies \(V_1=t\), and the remaining
entries are the reversed negatives of the \(n-2\) extra
coordinates. The dual cutoff disappears on each shell by
supercuspidal support, since the bottom row is bounded there.
Both factors are monomials, so this coefficientwise comparison
proves equality. For the original test \(\chi\), absorption in
\(\pi\) introduces on the dual side the sign
\(\chi(-1)^{n-1}\) from the two reversing matrices of sizes
\(n,n-1\), precisely the sign of the functional equation.
Additive-character covariance gives the general normalization.

\begin{lemma}\label{lem:direct-jpss}
Let $\Pi,\tau$ be supercuspidal of ranks four and two. The two
standard unnormalized
intertwiners for the normalized induction of
\(\tau^\vee|\det|^z\otimes\Pi\), with radical lattices of
volume one, have composite of absolute scalar
\[
                     q^{-a(\Pi\times\tau)} ,
\]
where \(a\) is the JPSS conductor. Thus the local intertwining
calculation of the type conductor gives the JPSS exponent.
With conductor ideal \(\pp_F\) and the corresponding
self-dual measures the composite acquires \(q^8\), giving
the Swan exponent instead.
\end{lemma}
\begin{proof}
We use $\psi$ of conductor ideal $\OO_F$ and self-dual coordinate
measures. Take Whittaker functions $W,U$ for $\Pi,\tau$ with
characters $\psi,\bar\psi$, respectively, nonzero at the identity.
Write \(n(t)=1+tE_{12}\) in rank two, \(N=\{n(t)\}\),
\(G=\GL_2(F)\), \(d g=|\det g|^{-2}d_{\rm add}g\)
and use the quotient measure on \(N\backslash G\).
Write
\[
 P(g)=\begin{pmatrix}0&I_2\\ g&0\end{pmatrix},\qquad
 n_+(V)=\begin{pmatrix}I_2&V\\0&I_2\end{pmatrix},\qquad
 \Phi(g)=\int W(P(g)n_+(V))\psi(-V_{21})\,dV.
\]
On any fixed determinant shell the integrand is compactly
supported in \((Ng,V)\). Indeed the supercuspidal Whittaker
support is compact modulo the upper unipotent and centre.
The determinant fixes the absolute value of the central scalar.
The lower two rows after unipotent multiplication are
\((v g,v g V)\) for \(v\in N\), so \(v g\) and its inverse
are bounded and then \(V\) is bounded. Also
\(\Phi(n(t)g)=\psi(t)\Phi(g)\).

In the functional equation of \cite[Theorem~2.7(iii), (2.7.2)]{JPSS}
take \(r=4\), \(t=2\), \(j=0\), \(k=1\). Write
$w_j$ for the reversing matrix and $x$ for a row of length two.
Multiplication gives
\[
 w_4\begin{pmatrix}g&0&0\\x&1&0\\0&0&1\end{pmatrix}^{-t}
 \diag(I_2,w_2)
 =P(w_2g^{-t})\,n_+(-x^t e_2^t).
\]
The map \(g\mapsto w_2 g^{-t}\) preserves quotient measure, by conjugating inverse transpose by \(w_2\) and then right translating. It sends the unipotent parameter to its negative under that conjugated automorphism. The column substitution has determinant of absolute value one independently of \(g\). The integrals contain
\[
 W(\diag(y,I_2))U(y)|\det y|^{s-1},
 \qquad
 W(P(y)n_+(c e_2^t))U(y)|\det y|^s,
\]
over \(N\backslash G\), with the extra column \(c\) integrated
in the dual. Translate \(W\) on the right by
\(n_+(u e_1^t)\diag(n(-t),I_2)\) and integrate
with \(\psi(-u_2+t)\,du\,dt\) over increasing balls,
taking the column limit first. We may work coefficientwise
in the determinant, since the gamma factor is a monomial.

On the direct side Fourier inversion sets the bottom row of
\(y\) equal to \((0,1)\). Modulo \(N\) the remaining matrix
is \(\diag(a,1)\). The second integration sets
\(a=1\) by \(\psi((1-a)t)\). The quotient density at this
point is one, by the chart with upper right entry zero.
Thus the result is \(W(1)U(1)\). For the dual use
\(g=y n(-t),\ V=n(t)[u,c]\), so \(V_{21}=u_2\).
For bounded \(t\) the column cutoff disappears on each shell
by the compactness just proved. Consequently
\begin{equation}\label{eq:normala}
 \int_{N\backslash G}\!\Phi(g)|\det g|^s
        \int_F U(g n(t))\psi(t)\,dt\,d\dot g
    =\omega_\tau(-1)^3\gamma(s,\Pi\times\tau,\psi)W(1)U(1).
\end{equation}
We use the usual sign convention of \cite{JPSS}. Reversing this
convention changes only a unitary constant independent of
\(s\), which does not enter the conductor.
Here and below the inner integral is cut off first and the
limit taken after integration on the determinant shell.

Write \(w_{p,r}=\left(\begin{smallmatrix}0&I_p\\I_r&0\end{smallmatrix}\right)\)
and \(u_{p,r}(X)\) for the upper unipotent with off-diagonal
\(p\)-by-\(r\) block \(X\). In the induction from \((2,4)\)
take a section supported on the open cell, with value
\(\phi(Z)U'\otimes W\) at \(w_{2,4}u_{4,2}(Z)\), where
\[
 U'(g)=U(w_2 g^{-t} w_2),\qquad
 \int\phi(Z)\psi(-Z_{41})\,dZ=1
\]
and \(w_2\) reverses the two coordinates. Here \(U'\) realizes
the dual with character \(\psi\). Its Jacquet integral before
intertwining is \(U(1)W(1)\). We use the same open-cell
normalization for the Whittaker functional of the opposite
induction. The scalar relating it after intertwining to the
first functional is denoted by \(C(z)\).

In the double integral the argument of the section is
\[
 w_{2,4}u_{4,2}(Y)w_{4,2}u_{2,4}(X)
   =\begin{pmatrix}I_2&X\\Y&I_4+YX\end{pmatrix},
 \qquad X=[V,X_2],\quad Y=\binom{A}{I_2}g .
\]
The last parametrization has full measure. Direct parabolic
elimination gives open coordinate and Levi blocks
\[
 Z=\binom{g^{-1}+VA+X_2}{-A},\qquad
          -g^{-1},\qquad n_+(A)P(g)n_+(V).
\]
The factor \(\psi(A_{21})\) is exactly \(\psi(-Z_{41})\).
The outer Jacquet phase is \(\psi(-V_{21})\), the measure
of \(Y\) is \(|\det g|^4\,dA\,dg\), and the normalized
induction multiplier is \(|\det g|^{-3-z}\).
Thus on each determinant shell the result is the integral
of \(\Phi(g)U'(-g^{-1})|\det g|^{1-z}\) over \(G\), with
the cutoff justified below. Writing \(g=n(t)l\) and
\(l^*=w_2 l^t w_2\), this is
\begin{equation}\label{eq:normalb}
 \omega_\tau(-1)
 \int_{N\backslash G}\!\Phi(l)|\det l|^{1-z}
             \int_F U(l^* n(t))\psi(t)\,dt\,d\dot l .
\end{equation}
On \(l_{21}\ne0\) one has
\(l^*=n(b)l n(-b)\), with
\(b=(l_{22}-l_{11})/l_{21}\).
The shift \(t\mapsto t-b\) cancels the left Whittaker phase.
Thus \eqref{eq:normalb} is \eqref{eq:normala} at \(s=1-z\) up to the indicated signs.

First, on a fixed shell lift the quotient integral with a
compact locally constant weight of integral one on each
left \(N\)-fiber over the compact support, using local sections.
For \eqref{eq:normala} there is pointwise left invariance. In unfolding
\eqref{eq:normalb} use this lift in the full Haar integral before taking
the limit, with the cutoff described below.
The large \(t\) shells integrate to zero uniformly even
on restricting \(|l_{21}|\) to any subset of its values.
For \eqref{eq:normala} change \(l\) on the right by
\(\diag(a,1)\) for \(a\) sufficiently close to
one. For \eqref{eq:normalb} change \(l\) on the left by
\(\diag(1,a)\) so that \(l^*\) changes on
the right by \(\diag(a,1)\). The compact
weights and \(\Phi\) stay fixed, and right smoothness of
\(U\) replaces \(t\) by \(a t\). Averaging over these units
annihilates the additive phase on every sufficiently large
shell. This works also when the cutoff on \(|t|\) depends
on absolute values of entries of \(l^{-1}\). In particular
one may first bound \(|l_{21}|\) away from zero, make the
bounded shift by \(b\) and then remove this restriction.
The remaining bounded integrals give no contribution
supported on \(l_{21}=0\).

The Jacquet cutoff giving \eqref{eq:normalb} may be taken
on rectangular boxes in \(X\). For an induction from two
blocks use the compact subgroups of the full upper
unipotent given by entry ideals
\(\pp_F^{-(j-i)R}\) in positions \(i<j\).
Integrate over the cross block of this subgroup. The
resulting open-cell integral is equivariant for the entire
subgroup, by the two Levi Whittaker laws, translation in
the cross block, and preservation of its box under Levi
unipotents. For any section a sufficiently large twisted
average puts it in the open cell. Indeed in the Bruhat
filtration by block shuffles every other cell has a simple
root subgroup carried into the inducing radical. This
acts trivially on the fiber and nontrivially under the
generic character. The twisted coinvariants of that cell
are zero, by compact induction from its stabilizer, and
exactness follows by compact averaging. The finite filtration shows that a fixed section
has zero class in the twisted coinvariants of the quotient
by the open-cell sections. Thus after one
fixed such average the restriction to the open cell has
compact support. The original box integrals therefore
stabilize to the normalized Jacquet functional. This
argument also gives its uniqueness from uniqueness
on the two Levi blocks.

Take \(\Re z\) initially large for absolute convergence
of the standard intertwiner. The stabilized identities
hold coefficientwise in \(q^{-z}\). Indeed the finite
outer box integrals are holomorphic there and stabilize
pointwise, hence stabilize as functions by the identity
theorem applied to their consecutive differences on
a common half-plane. More explicitly, the union of the
zero sets of all nonidentically zero differences is
countable, so evaluation outside it suffices. For a
fixed box the determinant coefficients can be extracted
in this region of absolute convergence. For the open
section being used, the only \(z\)-dependence after
parabolic elimination is \(|\det g|^{-z}\), so extraction
is precisely integration on a fixed determinant shell.

On a fixed shell, \(V\) is bounded as above and
\(Z,A\) range over compact sets. Thus for large boxes
the restriction on \(X_2=Z_1-g^{-1}-VA\) is precisely
the entrywise box restriction on \(g^{-1}\), and the
\(Z\)-integral gives one. With \(g=n(t)l\) and the
compact lift in \(l\), this restricts \(|t|\) by bounds
depending only on the absolute values of the first
column of \(l^{-1}\), tending uniformly to infinity.
These restrictions are invariant under replacing the
lift by a bounded left unipotent translate once the
boxes are large. This proves the stated interpretation
of \eqref{eq:normalb} and the comparison with \eqref{eq:normala}.

Consequently \(C(z)\) agrees up to a unitary sign with
\(\gamma(1-z,\Pi\times\tau,\psi)\). For the reverse
intertwiner apply \(g\mapsto w_6g^{-t}w_6\) with the
reversing matrix \(w_6\), exchanging the block orders,
dualizing the inducing data and replacing \(\psi\) by
\(\bar\psi\). All radical measures are preserved. This
gives the reverse coefficient up to sign as
\(\gamma(1+z,\Pi^\vee\times\tau^\vee,\bar\psi)\).
The product is the scalar of the composite since the
Whittaker functionals use the same open-cell normalizations.
Its absolute value is \(q^{-a(\Pi\times\tau)}\) by
the JPSS functional equation and the absence of Euler
factors for unequal-rank supercuspidals. This proves
the claimed local normalization. At conductor ideal
\(\pp_F\) each additive coordinate of a self-dual
measure gains \(q^{1/2}\) relative to volume one on
\(\OO_F\). There are eight coordinates in each
intertwiner, accounting for exactly the factor \(q^8\)
used above.

\end{proof}

In characteristic two the same calculation determines the individual
factor. Lemma~\ref{lem:local-transfer-quartic-quadratic} gives the
orientation for the order \((4,2)\) of the blocks.

\smallskip
\noindent\emph{The smaller conductor calculations.}
We give the corresponding local normalizations for supercuspidal
pairs of ranks \((3,2)\) and \((2,2)\). Write \(d=1,0\),
respectively, for the difference of ranks. The open section above
uses \(Z\) of size \((2+d)\)-by-\(2\) and phase
\(\psi(-Z_{2+d,1})\). Now \(V\) has size \(2\)-by-\(d\)
and \(A\) size \(d\)-by-\(2\). The lower Levi block is
\[
 \begin{pmatrix}I_d&A\\0&I_2\end{pmatrix}
 \begin{pmatrix}0&I_d\\g&0\end{pmatrix}
 \begin{pmatrix}I_2&V\\0&I_d\end{pmatrix},
 \qquad Z=\binom{g^{-1}+VA+X_2}{-A}.
\]
Indeed its first two columns are \(Y\), and multiplication by
\(Z\) gives the last two columns of the lower block row of the
double integral. The first Levi block remains \(-g^{-1}\).
The measure factor \(|\det g|^{2+d}\) and the induction
multiplier \(|\det g|^{-2-d/2-z}\) give
\(|\det g|^{d/2-z}\).

For \(d=1\) take \(j=k=0\) in \cite[(2.7.2)]{JPSS}.
The dual has no extra column, and the substitution
\(g\mapsto w_2g^{-t}\) gives the indicated middle permutation
block with determinant power \(s-1/2\). Translate \(W\) by
\(n_+(u)\diag(n(-t),1)\), with \(u\) a single column.
The two Fourier inversions on the direct side are unchanged.
On the dual side \(V=n(t)u\) gives the phase \(\psi(-V_{21})\),
and \(\psi(A_{11})=\psi(-Z_{31})\) on the intertwining side.
Thus \eqref{eq:normala} and \eqref{eq:normalb} hold up to
unitary constants with powers \(s-1/2\) and \(1/2-z\).
All shell bounds above apply with the missing column deleted.

For \(d=0\) both \(A,V\) are absent. The outer Jacquet phase
\(\psi(-(X_2)_{21})\) now supplies
\(\psi(-Z_{21})\psi((g^{-1})_{21})\). Accordingly put
\[
             \Phi(g)=W(g)\psi((g^{-1})_{21}).
\]
This has the required left character, with compact support
modulo \(N\) on each shell. In \cite[(2.7.1)]{JPSS} take the
row test function of integral one constant on a shrinking ball
about \(e_2^t\) and zero elsewhere. Translate \(W\) by \(n(-t)\)
and average against \(\psi(t)\,dt\) on increasing balls, taking
the row limit first. The direct integral again gives \(W(1)U(1)\).
In fact fixing the bottom row near \(e_2^t\) bounds the central
scalar on the support of \(U\), so for bounded \(t\) the row
specialization stabilizes on a compact quotient. The remaining
phase at \(\diag(a,1)\) is \(\psi((1-a)t)\). On the dual side,
after inverse transpose and reversal the Fourier test is at
\(e_1^t y^{-t}\). On a fixed shell its value stabilizes to
\(\psi((y^{-1})_{21})\) for bounded \(t\) by the support of
\(U(y)\) modulo \(N\). Putting \(g=y n(-t)\) preserves this
phase. These are precisely the two integrals above with powers
\(s-1\) and \(-z\). The large-\(t\) argument applies unchanged
to this \(\Phi\). Here take Laurent coefficients in the dual
convergence region \(\Re s\ll0\), corresponding to \(\Re z\gg0\).
For each large \(t\)-cutoff the direct integral is already constant
as a Laurent polynomial for all sufficiently small row balls.
This justifies the comparison even when the gamma factor is not
a monomial.

Thus in both smaller cases the ratio after intertwining is
\(\gamma(1-z,\Pi\times\tau,\psi)\) up to a constant of modulus
one. For \(D=\Pi\times\tau\), composing with the reverse gives,
up to such a constant,
\[
 q^{-a(D)}\,
 \frac{L(z,D^\vee)L(-z,D)}
      {L(1-z,D)L(1+z,D^\vee)} .
\]
In particular one keeps the Euler quotient in equal ranks.
With \(d_L\) the degree of the reciprocal Euler polynomial,
the Swan convention there is \(a(D)-4+d_L\).

\smallskip
\noindent\emph{From covers to the two volumes.}
For ranks \((4,2),(3,2),(2,2)\), write the
inducing supercuspidals as \(\sigma_1,\sigma_2\),
including the unramified parameters, and assume their inertial
classes are distinct. Thus the pair to be measured is
\(\sigma_1^\vee\times\sigma_2\). Let \(P=MU\) and
\(\bar P=M\bar U\) be the two parabolics. Take a cover
\((J,\lambda)\) of the product of their maximal simple types
\((J_M,\lambda_M)\), as in \cite[Introduction, no.~2, and
\S1.5]{BKSem}. In either normalized induction the multiplicity
of \(\lambda\) is one.

Indeed projection to the \(U\)-Jacquet module is injective on
the \(\lambda\)-isotypic space. The kernel there is stable
under \(J_M\), hence under \(J\), since both radical factors
act trivially. To see injectivity, take a positive
central element \(z\) of \(M\) and invertible Hecke operator
of the cover, with support \(JzJ\), using the convention of
integration against the action of \(g\). By the two Iwahori
decompositions and contraction, its \(k\)-th power is supported
on \(Jz^kJ\). Indeed in the middle \(J\) of
\(Jz^iJz^jJ\), move the upper radical to the left and
the lower radical to the right, for \(i,j\ge0\).
If a copy of \(\lambda\) maps to zero, its
finite-dimensional space is killed by averaging over
\(z^{-k}(J\cap U)z^k\) for large \(k\). Thus projecting
its \(z^k\)-translate to \(\lambda\) gives zero, since
\(J\cap U\) acts trivially on \(\lambda\). More explicitly, the Hecke action on
\((\lambda^\vee\otimes V)^J\), for the induced space \(V\),
integrates the tensor of the matrix kernel and \(V(g)\).
Each vector from that copy is therefore carried into
\(\lambda^\vee\) tensored with the \(J\)-span of its
\(z^k\)-translate. The latter contains no \(\lambda\),
so the invariant output vanishes, contradicting invertibility.
For \(\bar U\) use the positive element supplied for
\(\bar P\) separately by the definition of a cover. By the geometric lemma
and cuspidality the only Jacquet constituents are the given
product and, in equal ranks, its swap. Only the first contains
\(\lambda_M\), with multiplicity one by maximal simple type
theory. This bounds the multiplicity, and the sections supported
on \(PJ\), respectively \(\bar P J\), extending the fixed
embedding of \(\lambda_M\) at one attain it.

The standard intertwiner therefore carries one such embedding
to a multiple of the other. Evaluation at one gives exactly
\(\vol(J\cap\bar U)\), since \(PJ\cap\bar U=J\cap\bar U\).
This holds first in the convergence half-plane and then by
continuation. Reversing the roles gives \(\vol(J\cap U)\).
With volume one on each integral rectangle the product is
therefore \(q^{-a(\sigma_1^\vee\times\sigma_2)}\), by the
preceding calculations. With dual measures for conductor ideal
\(\pp_F\) it is \(q^{-\Sw(\sigma_1^\vee\times\sigma_2)}\).

\smallskip
\noindent\emph{Truncation and the choice of order.}
We verify the independence needed in \cite[(5.1.1)]{BH17}
directly. For \(z>0\), truncate a character on an order of
period \(e_i\) to \(H^{m_i+1}\), where
\(m_i=\lceil e_i z\rceil-1\). Above the normalized level
use the trivial class. Otherwise, if the stratum at \(m_i\)
is no longer simple, use an equivalent simple approximation
\(\gamma\). The group \(H^{m_i+1}\) and the set of simple
characters there are unchanged, and the restriction extends
to a full simple character for \(\gamma\)
\cite[Ch.~3]{BK}. This is the first reduction in the proof
of the lemma in \cite[\S5.3]{BH17}.

Here is why this truncation commutes with passage to a common
order. Choose \(e\) divisible by the periods, put
\(b_i=e/e_i\) and \(m=\lceil ez\rceil-1\). Thus
\[
 \lfloor m/b_i\rfloor=m_i,\qquad
 b_i m_i\le m<b_i(m_i+1).
\]
Enlarge each chain by taking copies of its lattice sequence
\(\Lambda_i(\lceil j/b_i\rceil)\) at all cyclic offsets
modulo \(e\), with equal multiplicities. This gives a strict
principal chain of period \(e\). Choose multiplicities so
the quotient dimensions coincide for all chains and each
offset occurs at least twice. The resulting orders may be
identified. Acting diagonally on the copies multiplies matrix
orders in grades by \(b_i\). It also multiplies the critical
exponent by \(b_i\), by \cite[\S5.1]{BKSem}.
Thus the same approximation remains equivalent and simple
at \(m\).

Transfer the full character and the full extension for
\(\gamma\) to this order. Their restrictions to the common
\(H^{m+1}\) agree. Indeed on each copy the diagonal group is
the original \(H^{m_i+1}\), since
\(\lceil(m+1)/b_i\rceil=m_i+1\), and the characters restrict
to the original ones by \cite[\S\S5.2, 5.4, Lemma]{BKSem}.
For this application shift the indices to put the chosen copy
at offset zero. In the notation of that lemma \(\Lambda^1\)
is its original strict chain of period \(e_i\), repeated only
in forming the direct sum. The complement \(\Lambda^0\) is
still strict of period \(e\). For a full character first use
the lemma at grade one, then restrict. For the truncated
character of the simple approximation use it at grade \(m+1\).
The two characters are trivial on the off-diagonal unipotent
factors by the same decomposition. These factors and the
diagonal groups generate \(H^{m+1}\) by block elimination.
The truncated character for \(\gamma\) thus realizes the same
ps-character as before, since the simple-pair index is
\(\lfloor m e(F[\gamma]/F)/e\rfloor
 =\lfloor m_i e(F[\gamma]/F)/e_i\rfloor\)
and restriction to one copy is transfer.

We spell out the role of the degree in the intertwining
criterion. For equal endo-classes, \cite[(8.4), (8.6)--(8.7)]{BHLift}
gives equal levels and intertwining on the common order.
At the same index \(m\), (7.18) there gives conjugacy by a
unit of that order. In particular at \(m=0\) we can conjugate
the full characters, hence also all their restrictions.
Conversely, if the two positive truncations intertwine, the
last nontrivial grades coincide by the first paragraph of the
proof of (8.4) there. Thus (7.18) applies to the two simple
approximations at \(m\). It gives equality of the sets of
simple characters after conjugacy, so (8.3) gives equality
of field degrees as well. This is exactly the missing degree
condition in (8.6). A trivial truncation is separated from
a positive one already by its last grade. This proves
independence, since any two orders can be enlarged as above. In particular if
\(t\) is the first grade of agreement on the common order,
the truncated classes coincide exactly for \(z>t/e\).
Thus \(x=\mathbb A(\Theta_1,\Theta_2)=t/e\) is intrinsic.
The ultrametric inequality follows by transitivity of equality
at each \(z\). By \cite[\S8.2]{BKSem} this is precisely the
least normalized common approximation level, with \(t=n\)
at the larger level \(d=n/e\) if there is no earlier agreement.

\smallskip
\noindent\emph{The lattice indices.}
Keep the hypothesis of distinct inertial classes. Write
\(n_i=\dim_F V_i\) for the block sizes and \(d\) for the
larger normalized level. Use the direct sum lattice sequence of
period \(e\) in \cite[\S8.2]{BKSem}, or the interleaved chain
of \S7.2 there for a single endo-class. Put \(n=ed\). Denote
the upper and lower rectangular lattices of maps shifting by
at least \(k\) grades by \(A_k^+,A_k^-\). At conductor ideal
\(\pp_F\) the trace annihilator of \(A_k^+\) is \(A_{1-k}^-\).
Indeed in a splitting basis the entry of weight difference
\(w_i-w_j\), for weights in \(e^{-1}\mathbf Z\), has exponent
\(\lceil k/e+w_j-w_i\rceil\). The opposite exponent at
\(1-k\) is one minus this integer. In particular
\(A_0^+,A_1^-\) have product of volumes one.

At \(x=d>0\) the levels differ or the leading polynomials
are coprime, by the lemma of \cite[\S8.3]{BKSem} at grade
\(n-1\). Take the cover there, with upper
rectangle \(A_0^+\) and lower rectangle \(A_{n+1}^-\).
The inverse leading coefficient on a block of level \(d\)
shifts its chain by exactly \(n\) grades. Composition on that
side carries \(A_1^-\) onto \(A_{n+1}^-\) with modulus
\(q^{-n_1n_2d}\), giving pair Swan \(n_1n_2d\).
For clarity, with the repetitions of \cite[\S2.8]{BKSem}
the diagonal part of grade \(n\) on block \(i\) is its
original grade \(\lceil ne_i/e\rceil\). It is the last
character grade on a top block and strictly above that grade
on a lower block. Thus for unequal levels put the top block
first and use zero second coefficient in
\cite[\S\S3.6, 3.9]{BKSem}. This includes a level-zero
second block, whose inflated finite cuspidal type is trivial
on this positive grade. In each case the block groups contain
the indicated diagonal congruence subgroups, on which the
restrictions are multiples of precisely the required character.

If both levels are zero, take the inverse image of the upper
block parabolic over the residue field with the two inflated
finite cuspidal types. Its rectangles are integral and
maximal-ideal matrices. Here we can verify the needed
multiplicity directly. In each block the first congruence
invariants of the supercuspidal are exactly its finite cuspidal
type. Indeed in its compact induction from the centre times
the integral group a noncentral Cartan translate would give
invariants under a proper finite parabolic radical. For a
diagonal representative, the entries across any strict gap
in its ordered exponents supply that radical by conjugation
of first congruence entries. Cuspidality excludes these
invariants.

By Iwasawa decomposition, taking first congruence invariants
of either full induction thus gives finite parabolic induction
of the two cuspidals. The multiplicity sought is the dimension
of the intertwining space from their upper parabolic induction
to this finite induction. In the finite Mackey decomposition
a double coset splitting a block again forces proper radical
invariants. Only the matching of whole blocks remains.
A second matching would interchange equal blocks with isomorphic
cuspidals, contrary to distinct inertial classes. Thus both
multiplicities are one by Schur's lemma, and evaluation of
the intertwiners as above gives volume product one.

Suppose now that \(d>0\) and one block is a minimal quadratic
type of level \(d\), with common approximation at distance
\(x<d\). Put \(t=ex\) as above.
For \(x=0\) use the homogeneous construction of
\cite[\S7.2]{BKSem} instead. The coefficient field \(E\)
of the common approximation is quadratic since it acts on
both blocks and the leading quadratic grade is nonscalar.
In particular the approximating coefficient \(\gamma\) is
minimal. Write \(B_k^\pm\) for the \(E\)-linear maps in
\(A_k^\pm\). For \(0<t<n\) order the blocks as in the
lemma of \cite[\S8.4]{BKSem}, putting a non-null derived
stratum first. Then \(te_1/e\) is integral as required in
\S6.1 there. The second derived polynomial is coprime to the
first, with \(X\) used for a null block or a nonintegral
second grade. This is the two-block construction of their
\S8.4 via Corollary~6.6. Interchanging the block order
interchanges the radicals in the volume product.

The two rectangles of \cite[\S\S5.6, 6.1, 8.4]{BKSem} are
\[
 B_0^++A_a^+,\qquad B_{t+1}^-+A_b^-,
 \qquad
 a=\min\{n-t,\lceil n/2\rceil\},\quad b=n+1-a.
\]
In fact the lower rectangle is the grade \(t+1\) subgroup
of the simple character, giving
\(b=\max\{t+1,\lfloor n/2\rfloor+1\}\).
For the upper one use (6.1.1) there. On a strict enlargement
the critical exponent is \(-n\) and
\(\mathfrak N_{-n}\) is the full order. Multiplying it on
the left by the \((n-t)\)-th power of the centralizer
radical gives the full grade \(n-t\) lattice. Indeed in an
adapted \(E\)-basis each target line admits a source line
with an \(E\)-linear shift of exactly \(n-t\), since the
enlarged chain has every grade. Each entry of a map of grade
at least \(n-t\) thus factors through such a shift.
The other summand of \(\mathfrak M_t\) in \S5.6 contributes
grade \(\lceil n/2\rceil\) modulo the centralizer.
Project back to the original blocks as in that section.
At \(t=0\) these same rectangles follow directly from
\(J\cap U\) and \(H^1\cap\bar U\) in \S7.2 there.

For either sign and \(i\le j\), the length of
\(B_i^\pm/B_j^\pm\) is half that of \(A_i^\pm/A_j^\pm\).
Indeed split the two chains into weighted \(E\)-lines.
For each pair of lines, at each actual shift of the
\(E\)-valuation the graded space of all \(F\)-linear maps
has residue dimension \(e_E f_E^2\), where \(e_E,f_E\)
are the ramification index and residue degree. There are
\(e_E\) source grades modulo \(\varpi_F\), each giving
a map of two \(f_E\)-dimensional residue spaces. Multiplication
maps have dimension \(f_E\) on that shift, and \(e_E f_E=2\).
This computation uses no separability.

Writing \(L(i,j)\) for the length of \(A_i^-/A_j^-\),
the negative base-\(q\) logarithm of the volume product is
therefore
\[
 \tfrac12\{L(1-a,1)+L(1,b)+L(1,t+1)\}.
\]
Here trace duality gives the first term. The first two
lengths sum to \(n_1 n_2 d\) by the exact shift
\(\gamma^{-1}\), since \(b-(1-a)=n\). The last is
\(n_1 n_2 x\). Indeed if \(t>0\), \cite[\S8.4]{BKSem}
gives a block of original period \(e_i\) with
\(t e_i/e\) integral. Its maximal simple type has a
principal chain, so an invertible shift by this many original
grades exists. Composing on that side gives the claimed
index. This proves the pair Swan formula
\(n_1 n_2(d+x)/2\). At \(x=d\) this agrees with the
separated calculation, and at \(x=0\) the last length vanishes.

\smallskip
\noindent\emph{The quadratic self-pair.}
An unramified translate can be absorbed in the spectral variable.
For \(\tau^\vee\times\tau\) we may also twist \(\tau\) to
minimal depth. Use unitary data and an additive character \(\psi\)
of conductor ideal \(\pp_F\). Write \(J\) for the inducing
group, compact modulo the centre, and \(\Lambda\) for its type.
We specify an upper character \(\psi'(x)=\psi(c x)\) occurring
on \(J\cap N\), and write \(\pp_F^l\) for its conductor ideal.

For odd Swan \(m=2b-1\) use the integral basis \(1,\pi_E\) of
the totally ramified quadratic coefficient field \(E\). Here
\(J=E^\times(1+\frP^b)\) for the radical of its chain order.
Both simple-character and Heisenberg groups are
\(U_E^1(1+\frP^b)\), since
\(\lfloor m/2\rfloor+1=\lceil m/2\rceil=b\).
Thus \(\Lambda\) is a character for either parity of \(b\).
An upper unipotent in \(J\) lies in \(1+\frP^b\), as is seen
by applying it to the first basis vector. For an ordinary
coefficient \(\beta\) of order \(-m\) in \(E\), we may take
\(c=\beta_{21}\), of order \(-b\) since \(\varpi_F^b\beta\)
is a uniformizer. Thus \(l=b+1\).

At positive integral minimal depth \(r\) use an integral basis
starting with one in the unramified quadratic coefficient field.
Now \(J=E^\times(1+\frP^{\lceil r/2\rceil})\) with
\(\frP=\pp_F M_2(\OO_F)\). Any character occurring on
\(J\cap N\) extends to \(N\) and agrees on the ordinary grade
\(\lfloor r/2\rfloor+1\) with the character of
\(\beta_{21}\), of order \(-r\) by regularity. Thus
\(l=r+1\), even for the higher-dimensional type. At depth
zero use \(J=F^\times\GL_2(\OO_F)\) and \(l=1\), by finite
cuspidality.

Choose a unit eigenvector \(v\) for this character. The
Whittaker seed supported on \(NJ\) with value
\(\langle\Lambda(j)v,v\rangle\) at \(j\in J\) is obtained
by integrating the inducing vector supported on \(J\) against
\(\psi'^{-1}\) along \(N\), with \(J\cap N\) of volume one.
Pair it with its complex conjugate. The product has the same
positive integral over every supported determinant shell
modulo \(N\). The shell indices are \(f\mathbf Z\), with
\(f=1\) in the ramified case and \(f=2\) otherwise. Indeed
translation by \(\pi_E\) in the character case and by
\(\varpi_F\) in the other two cases preserves the product.

Take the row test \(\mathbf1_{\OO_F^2}\) in
\cite[(2.7.1)]{JPSS}. On \(g\in NJ\) the condition
\(e_2^t g\in\OO_F^2\) is \(v_F(\det g)\ge0\). In the
ramified case this follows since the coefficient of \(\pi_E\)
is integral on \(\pi_E^i\OO_E\) exactly for \(i\ge0\).
In the dual integral put \(h=w_2 g^{-t}\in NJ\) and
\(j=v_F(\det g)=-v_F(\det h)\). The Fourier test requires
\(e_2^t g=(h^{-1}e_1)^t\in\pp_F^l\OO_F^2\), which is equivalent
to \(j\ge 2l\).
Indeed the left unipotent of \(h\) fixes \(e_1\), and the
inverse field multiplier must carry one into
\(\varpi_F^l\OO_E\). At depth zero this is the central
valuation condition. Thus up to nonzero constants the integrals
are \((1-q^{-fs})^{-1}\) and
\(q^{-2l(1-s)}(1-q^{-f(1-s)})^{-1}\).
The reciprocal Euler degree is \(f\). Only quadratic or trivial
unramified self-twists are possible by the centre, the quadratic
one acts trivially on \(J\) when \(f=2\), and odd standard
conductor excludes it when \(f=1\). Consequently the conductor
at \(\psi'\) is \(a-4l=-2l\). The Swan exponent
\(2l-4+f\) is \(m\) for odd Swan, \(2r\) in the unramified
positive-depth case and zero at depth zero.

For the block sizes considered above, let \(d\) be the larger
normalized level and \(x\) the distance. If \(x=d\), then
\(\Sw(\sigma_1^\vee\times\sigma_2)/(n_1n_2)=d\). If \(x<d\)
and one block is minimal quadratic at \(d\), then
\[
 \frac{\Sw(\sigma_1^\vee\times\sigma_2)}{n_1n_2}=\frac{d+x}{2}.
\]
This includes \(x=0\), with the Euler correction just computed
for an unramified translate. Simultaneous contragredience inverts
both simple characters, preserving \(x\).

\section{Local restriction of quadratic types}\label{loc:restriction}\runningguide{Part \thepart\quad\S\thesection\qquad Local restriction of quadratic types}\label{app:A1}
\subsection{Tame transport of an ordinary quadratic type}\label{loc:tame-type}

In this section the residue characteristic is two. We make no
assumption on the characteristic of \(F\).
Let $R$ be irreducible of odd Swan $n$. An ordinary presentation of
its rank-two type consists of a chain, a coefficient $\gamma$ of
chain valuation $-n$ generating a ramified quadratic field $E/F$,
and the field character $\Lambda$, agreeing with the ordinary
trace law on the intersection with $1+\frP^{(n+1)/2}$.
Here and below the adjective ordinary refers to the linear trace
law on this subgroup. The field values at smaller depths are part
of the datum.

\begin{proposition}\label{prop:tamelabel}
Let $B/F$ be finite tame and put
$\Delta_{B/F}=\det\Ind_{W_B}^{W_F}1$. The restriction $R_B$ has
a presentation of level $e(B/F)n$, coefficient $\gamma$ and field
$EB$, with
\[
 \Lambda_B(z)=\Delta_{B/F}(T)^{v_{EB}(z)}
                     \Lambda(\Nm_{EB/E}z),\qquad z\in(EB)^\times .
\]
\end{proposition}
\begin{proof}
An irreducible quadratic representation of odd Swan is irreducible
on wild inertia. Indeed reducibility there would give either a scalar
action, hence integral break, or an orbit of length two obtained over
the unramified quadratic extension, again of even Swan. A tame extension
therefore preserves irreducibility and multiplies the break by its
ramification index. The trace character has conductor ideal
\(\pp_B\) by the tame different. The full label calculation
follows below. We write \(\beta=\gamma\) for the coefficient and
\(\delta_{B/F}=\Delta_{B/F}\).

\proofstep{1}{Unramified restriction of quadratic types}\hypertarget{proofstep:163617}{}\hypertarget{proofstep:163686}{}\label{calcs:A1.1}  Let \(F\) be a nonarchimedean local field of residue characteristic two, \(F_r/F\) unramified of degree \(r\), and \(R\) an irreducible two-dimensional Weil representation of twist-minimal Swan conductor \(n=2h+1\). Choose a character \(\psi_F\) of conductor ideal \(\pp_F\) and put \(\psi_r=\psi_F\circ\Tr_{F_r/F}\). In its ramified simple stratum write \(\beta\) for the coefficient, \(E=F[\beta]\), \(v_E(\beta)=-n\), and \(E_r=EF_r\). Write \(\Lambda\) for the character of the extended type over \(F\) and \(\Lambda_r\) for the character of the type of \(\pi_{F_r}(R|_{W_{F_r}})\) with coefficient \(\beta\). For every such \(R\) and every \(r\ge1\) one has

\[
\Lambda_r(u)=\Lambda(N_{E_r/E}u)\quad(u\in U_{E_r}^{1}),\qquad
\Lambda_r(x)=(-1)^{(r-1)v_{E_r}(x)}\Lambda(N_{E_r/E}x)\quad(x\in E_r^\times).
\]

\proofstep{2}{Recovering the stratum and label}\hypertarget{proofstep:164560}{}  We require the local rank-two standard correspondence (including centre, twists and the ordinary odd-level one-term formula), the local rules for arithmetic constants and the finite-field trace formula below. We can dispense with a separate theorem identifying the restricted ordinary stratum, even for the primitive inputs of the statement. We use the following steps in order. The scalar input here is the rank-two construction from twisted standard factors, not a rank-two pair identity. See \cite[\S\S25.5, 50.2--50.3]{BHGL2}.

\proofstep{3}{Recovering the ordinary matrix character}\hypertarget{proofstep:165284}{}  Put \(j=\lfloor h/2\rfloor+1,\ D_0=N_{E/F}\beta\). For any rank-two type of Swan \(2h+1\) the standard ratios for all characters trivial on \(U^j\) are \(\chi(D_0)^{-1}\). This follows from the one-term formula since these twists are trivial on the determinants of the ordinary group. Thus the class of the norm modulo \(U^j\) is intrinsic. It and the central character on \(U^{\lceil(h+1)/2\rceil}\) suffice to identify the ordinary matrix character. Indeed for another coefficient \(\beta'\) with the same data the scalar ordinary law gives
\[
 v(\Tr\beta'-\Tr\beta)\ge-\lfloor h/2\rfloor .
\]
In the respective integral bases \(1,t\) with \(t=\varpi^{-h}/\beta\), and similarly for \(t'\), the traces of the uniformizers agree modulo \(\pp^{h+1-\lfloor h/2\rfloor}\) and their norms modulo \(\pp^{j+1}\). We use \(\Tr t=\varpi^{-h}\Tr\beta/D_0\) and \(v(\Tr\beta)\ge-h\). The two companion matrices therefore differ by chain grade at least
\[
 \min\{2(h+1-\lfloor h/2\rfloor),2j+1\}\ge h+2.
\]
After inversion and multiplication by \(\varpi^{-h}\) the grade is at least \(-h\), as required for the ordinary group of grade \(h+1\). At a fixed ordinary character its extension is read on its intertwining group \(E^\times(1+\frP^{h+1})\), uniquely for the given representation by compact induction. We apply this criterion over each field with its own odd Swan.

\proofstep{4}{A principal-unit character average}\hypertarget{proofstep:166763}{}  First suppose \(R=\Ind_{W_H}^{W_F}\theta\). Its inducing quadratic field \(H\) is ramified because an induction from the unramified quadratic field has even Swan conductor. Keep \(H\) distinct in the notation from the type field \(E\). Set \(H_r=HF_r\), \(Q=|k_{F_r}|\), and \(\theta_r=\theta\circ N_{H_r/H}\). Mackey restriction and local reciprocity give \(R|_{W_{F_r}}=\Ind_{W_{H_r}}^{W_{F_r}}\theta_r\). Its unique break is still \(n/2\). Reducibility would give one-dimensional characters of this nonintegral break, contrary to Hasse--Arf. Its odd Swan implies twist minimality.

First perform the norm test below at \(b=0\), before using the following principal-unit average. Fix a uniformizer \(\varpi\) of \(F\) and put \(t=\varpi^{-h}\beta^{-1}\), a uniformizer of \(E\). The characters \(\Lambda_r\) and \(\Lambda\circ N_{E_r/E}\) agree on \(U_{F_r}^{1}\) by the central character and local reciprocity. The elements of \(U_{E_r}^1\) have unique expressions \(a(1+bt)\), \(a\in U_{F_r}^{1}\), \(b\in\OO_{F_r}\), because \((1,t)\) is an integral basis. Normalized multiplicative measure on these units agrees with normalized additive measure on the same set. Changing the coefficient of \(t\) from \(ab\) to \(b\) preserves it since \(a\) is a unit. Thus

\[
I_r=\int_{\OO_{F_r}}
 \frac{\Lambda_r(1+bt)}{\Lambda(N_{E_r/E}(1+bt))}\,db\ \in\{0,1\},\qquad I_1=1,\qquad \vol(\OO_{F_r})=1.
\]

Indeed \(I_r\) is the integral of the quotient character on the compact group \(U_{E_r}^1\). It equals one precisely when the characters agree on every principal unit.

\proofstep{5}{Eliminating the unknown character}\hypertarget{proofstep:168438}{}  For \(b\in\OO_{F_r}\) put \(\Delta=\varpi^{-h}b\), \(j=\lfloor h/2\rfloor+1\) and \(D(b)=N_{E_r/F_r}(\beta+\Delta)\). We use all characters \(\chi\) of \(\OO_{F_r}^{\times}/U_{F_r}^{h+1}\) whose restriction to \(U_{F_r}^j\) is \(\chi(1+x)=\psi_r(\Delta x)\). This is a character since \(2j\ge h+1\), and every such character of the subgroup extends to the finite abelian group. Set \(\chi(\varpi)=1\). On the period-two order, \(Y\in\frP_r^{h+1}\) has \(\tr Y\in\pp_{F_r}^{j}\) and \(\det Y\in\pp_{F_r}^{h+1}\). Thus twisting replaces the ordinary coefficient by \(\beta+\Delta\). The odd-level formula in \cite[\S25.5]{BHGL2} has one term. Dividing its values for the two types, as in the ratio calculation of \cite[\S52.2]{BHGL2}, and using the rank-two scalar comparison gives

\[
\Lambda_r(1+bt)
 =\psi_r(2\Delta)\,\chi(D(b))^{-1}
   \frac{w_{H_r}(\theta_r)}
        {w_{H_r}(\theta_r(\chi\circ N_{H_r/F_r}))}.
\]

Here \(w_{H_r}\) is the central epsilon factor for \(\psi_{H_r}=\psi_r\circ\Tr_{H_r/F_r}\). Induction of the two characters contributes the same Langlands constant, which cancels in this ratio. The \(2\Delta\) is the trace of the scalar matrix in rank two and is retained in mixed characteristic.

Let \(\delta=v_H(\mathfrak D_{H/F})\), \(A=a_H(\theta)=n+2-\delta\), and choose \(c\in H^\times\) with \(v_H(c)=n\). Both characters in the ratio have conductor \(A\): the scalar twist has break at most \(h<n/2\), and the ramified quadratic conductor--discriminant formula gives this equality over every \(F_r\). Here \(A>0\), since an unramified inducing character would be invariant under the quadratic involution. The conductor ideal of \(\psi_{H_r}\) is \(\pp_{H_r}^{\,2-\delta}\), so \(y\mapsto\psi_{H_r}(y/c)\) gives the primitive additive character needed in Tate's sum modulo \(\pp_{H_r}^A\). An unramified twist lets us take \(\theta\) unitary. The normalized Tate sums then have absolute value one. Multiplying the numerator by the conjugate of the denominator gives, with \(y,z\in(\OO_{H_r}/\pp_{H_r}^A)^\times\),

\[
\frac{w_{H_r}(\theta_r)}{w_{H_r}(\theta_r(\chi\circ N_{H_r/F_r}))}
 =Q^{-A}\sum_{y,z}
   \theta_r(z/y)\,\psi_{H_r}((y-z)/c)\,
   \chi\bigl(N_{H_r/F_r}(z/c)\bigr).
\]

Define \(P(b,z)=N_{H_r/F_r}(z/c)/D(b)\). This is a unit, since both numerator and denominator have valuation \(-n\). Its denominator can be written \(N_{H/F}(c)N_{E/F}(\beta)N_{E_r/F_r}(1+bt)\) when the numerator is written as \(N_{H_r/F_r}(z)\). The first two factors then have product a fixed unit. Average the preceding formulas over all extensions \(\chi\) of the prescribed character. By orthogonality the average of \(\chi(P(b,z))\) is zero outside \(U_{F_r}^{j}\). On \(U_{F_r}^{j}\) it is exactly \(\psi_r(\Delta(P(b,z)-1))\). The cardinality of the family of extensions cancels in this normalized average.

\proofstep{6}{One finite sum over all residue extensions}\hypertarget{proofstep:171407}{}  Take \(B>h\) with \(2B\ge A\) large enough that \(\Lambda\) on \(U_E^1\) is trivial on \(U_E^{2B}\). In mixed characteristic we can take \(B\) divisible by \(v_F(2)\). Put \(R_r^B=\OO_{F_r}/\varpi^B\) and \(S_r^B=\OO_{H_r}/\varpi^B\OO_{H_r}\). The average now reads

\[
\begin{aligned}
I_r={}&Q^{A-5B}
\sum_{\substack{b\in R_r^B,\;y,z\in (S_r^B)^\times\\P(b,z)\in U_{F_r}^{j}}}
 \Lambda(N_{E_r/E}(1+bt))^{-1}\,\theta_r(z/y)\\
&\hspace{15mm}\cdot\psi_{H_r}((y-z)/c)\,
  \psi_r(2\Delta)\,\psi_r(\Delta(P(b,z)-1)).
\end{aligned}
\]

The \(b\)-measure gives \(Q^{-B}\). In each Tate sum passing from unit level \(A\) to \(2B\) repeats each term \(Q^{2B-A}\) times. Together with \(Q^{-A}\) these are exactly the powers in the display. All terms after character averaging are independent of the choices of representatives at level \(B\). In particular \(B>h\) suffices for the final two additive characters.

These sums are Frobenius traces on one finite-type scheme over \(k_F\). In equal characteristic use \(R_r^B=k_{F_r}[T]/T^B\), with the two quadratic multiplication algebras in fixed integral bases. Their multiplication, norm determinants, and inversion on the unit locus are polynomial or regular operations; the displayed congruence is a closed condition on the appropriate open locus. In mixed characteristic, write \(B=eB_0\) with \(e=v_F(2)\). Then \((\varpi^B)=(2^{B_0})\). An Eisenstein presentation of \(\OO_F\) over \(W(k_F)\) gives \(R_r^B\) by the same finite free algebra over the length-\(B_0\) Witt ring \(W_{B_0}(k_{F_r})\) for every \(r\). The two ramified quadratic algebras use fixed integral bases over that algebra. Multiplication and field norms are polynomial operations, and inversion is regular on the unit locus. The condition \(P(b,z)\in U^j\) is a congruence on the truncation. All fixed negative-valuation scalars occur inside fixed additive characters, such as \(x\mapsto\psi_F(\varpi^{-h}x)\) or \(x\mapsto\psi_H(x/c)\), on integral quotients. This gives the finite Greenberg scheme and regular maps defining the sum. In equal characteristic the preceding polynomial construction supplies the same conclusion directly. Fixed negative-valuation scalars are handled as fixed additive characters on bounded integral quotients in either characteristic.

The truncated additive groups, the unit groups of the ramified quadratic multiplication algebras, and their principal-unit subgroups are smooth and connected. Indeed the additive spaces have affine coordinates in the
chosen bases, using Witt components in mixed characteristic.
Reduction to the residue field is projection to one coordinate.
Units form its nonzero locus and principal units its fibre at
one. Higher congruences in the sum can be imposed on the
reduced scheme, since we use only finite-field points.

For a group \(G\) on this list write \(F_q\) for the
\(q\)-power Frobenius. The Lang cover \(F_q(y)y^{-1}=x\)
has deck group \(G(k_F)\). At \(x\in G(k_{F_r})\) the
translation by arithmetic Frobenius of degree \(r\) is
\(\prod_{a=0}^{r-1}F_q^a(x)\), by telescoping.
With deck transformations permuting the basis of points,
take the inverse-character summand so that geometric
Frobenius gives the prescribed character on this product.
For an additive group this gives the sum of the conjugates.
These are the required unramified norms and traces, since
the chosen bases descend to the ground field. Pulling back along the displayed maps gives exactly the summand. The finite-field Grothendieck trace formula on this scheme, with compact supports, therefore gives \(I_r=\sum_i m_i\alpha_i^r\) for all \(r\ge1\), with \(m_i\in\mathbf Z\) and \(\alpha_i\ne0\) in an algebraically closed characteristic-zero coefficient field. The normalization \(Q^{A-5B}\) rescales each eigenvalue by \(q^{A-5B}\), \(q=|k_F|\). See \cite[Propositions~1.14 and~3.13, \S4.3]{CunninghamRoe} for the character sheaves and \cite[Tag~03V2]{Stacks} for the compact-support trace formula.

\proofstep{7}{The initial norm test}\hypertarget{proofstep:174753}{}  For the actual restricted coefficient with a priori unknown norm \(D_r^*\), form
\[
 J_r=\operatorname{Avg}_{\chi|_{U^j}=1,\ \chi(\varpi)=1}
  \chi(D_0)^{-1}\frac{w_{H_r}(\theta_r)}
 {w_{H_r}(\theta_r(\chi\circ N_{H_r/F_r}))}.
\]
The ordinary criterion and scalar compatibility show that this is the average of \(\chi(D_r^*/D_0)\), hence precisely the indicator of agreement of the two norm classes. No common coefficient has been assumed. Its Tate expansion is the sum above at the single point \(b=0\), deleting the \(b\)-measure and with prefactor \(Q^{A-4B}\). In particular averaging over the tame characters adds no denominator \(Q-1\), by the same orthogonality. Thus \(J_r\) is an integral linear combination of powers by the identical trace calculation. We apply the following idempotent argument first to \(J_r\). Since \(J_1=1\), it gives agreement for all \(r\). The centre is the norm pullback by the determinant, so the ordinary criterion over \(F_r\) now permits the coefficient \(\beta\). Only at this point use the principal-unit average \(I_r\) and its expansion above.

\proofstep{8}{Unramified propagation by idempotence}\hypertarget{proofstep:175878}{}  Apply the finite-sum argument of Lemma~\ref{lem:integral-trace}
first to the indicators \(J_r\), then to \(I_r\). Both have integral
multiplicities and value one at \(r=1\), so both are identically one.
This proves the principal-unit identity in the imprimitive case.

\proofstep{9}{Cubic restriction and the nonnormal sign}\hypertarget{proofstep:176748}{}  Let \(K/F\) be cyclic cubic, or a nonnormal tame cubic such that \(R_K\) is imprimitive. Write \(e=e(K/F)\), \(h_K=(e n-1)/2\), \(j_K=\lfloor h_K/2\rfloor+1\). We claim that the coefficient over \(K\) can again be taken to be \(\beta\). It has the requisite odd valuation in \(EK\), and on the scalar ordinary group its centre is correct by trace and norm. Explicitly, for \(v_K(x)\ge \lceil(h_K+1)/2\rceil\) the trace has valuation at least \(\lceil(h+1)/2\rceil\) and the higher norm terms have valuation at least \(h+1\). For the trace bound when \(e=3\), write \(h=2l\) or \(2l+1\), giving \(h_K=3h+1\). Thus the central ordinary law evaluates the norm as \(\psi_K(x\Tr\beta)\).

The norm class modulo \(U_K^{j_K}\) is Galois invariant in the cyclic case by the small standard ratios. In the nonnormal case first go to the normal closure \(K F_2\), where \(F_2/F\) is unramified quadratic. This is unramified over \(K\), so the imprimitive norm test just proved identifies the same norm class there, invariant under the full Galois group. In either case, divide the norm by \(D_0\) to obtain a unit class. It has a ground representative \(a\). For the ramified cyclic subgroup of order three average the unit lifts additively, then descend the remaining unramified congruence by residue digits. The precision on \(F\) is \(\lceil j_K/e\rceil=j\). In the unramified cubic case use residue digits alone.

Every tame character of \(K\) tests this norm by evaluation at its inverse. For a tame \(\mu\) of \(K^\times\), the representation
\(\Ind_{K/F}(\mu-1)-(\mu|_{F^\times}-1)\) is tame of virtual
dimension zero and determinant one by transfer. Apply
\cite[Theorem~4.6]{DeligneHenniart} against \(R\), whose slope
\(n/2\) is positive, and induce in dimension zero. This gives
\[
 \frac{w_K(R_K\mu)}{w_K(R_K)}
   =\frac{w_F(R\,\mu|_{F^\times})}{w_F(R)}
   =\mu(D_0)^{-1}.
\] Thus \(a\) has residue one. For any scalar \(\chi\) of height at most \(h\) one has
\[
 \frac{w_K((R\chi)_K)}{w_K(R_K)}
     =\left(\frac{w_F(R\chi)}{w_F(R)}\right)^3 .
\]
Indeed the tame permutation has determinant one in the cyclic case, unramified quadratic in the nonnormal case. Subtract that determinant and two trivial lines and apply the same tame formula. The extra unramified twist has identical multiplier on \(R\chi\) and \(R\) since their conductors agree. For \(\chi|_{U^j}=1\), norm pullback kills \(U_K^{j_K}\) by the tame trace bound, so this proves \(\chi(a)^3=1\). The relevant principal quotient is a two-group, hence the norm classes agree. The ordinary criterion proves the claim.

For \(v_F(c)\ge-h\) take a scalar of height at most \(h\) with coefficient \(c\) on \(U^j\). Norm pullback has coefficient \(c\) on \(U_K^{j_K}\), by \(\lceil2j_K/e\rceil\ge h+1\). The one-term formula in the last ratio gives
\[
 \Lambda_K(1+c/\beta)=\Lambda_F(1+c/\beta)^3.
\]
The additive and determinant evaluations already cube. These units and ground units exhaust the embedded field units. On \(\beta\) itself use the absolute standard constant. The square of the cubic induction constant is the permutation determinant at \(-1\), hence one. The nonnormal unramified quadratic multiplier is \((-1)^n=-1\) for conductor ideal \(\pp_F\). Therefore on all \(z\in E^\times\)
\[
 \Lambda_K(z)=\Lambda_F(z)^3
 \begin{cases}1&K/F\text{ cyclic},\\(-1)^{v_E(z)}&K/F\text{ nonnormal}.\end{cases}
\]
Here the central valuations and the odd valuation of \(\beta\) generate all valuations. For cyclic \(K/F\), on the entire principal group \(U_{EK}^1\), invariance of the label at the fixed coefficient gives \(\Lambda_K(u)^3=\Lambda_K(N_{EK/E}u)\). Hence the label is the full norm pullback there by injectivity of cubing on two-power roots. This proof works for the cyclic step whether the restriction is primitive or imprimitive.

\proofstep{10}{Primitive quadratic tests}\hypertarget{proofstep:180489}{} Suppose now that \(R\) is primitive.  Let \(r\ge1,\ L=F_r\). Choose a cubic \(K/F\) making \(R_K\) imprimitive. For clarity, the projective wild image of a primitive dyadic quadratic is \(V_4\). Indeed a characteristic single central involution of the wild image would give a preserved pair of eigenlines. Two different central involutions generate \(V_4\), its own centralizer in \(\mathrm{PGL}_2\), as seen by diagonalizing the first involution and interchanging its eigenlines by the second. The projective wild group is nontrivial by wild irreducibility. The action on the three involutions must be transitive by primitivity, and the stabilizer of one gives the desired cubic. Its two eigenlines are interchanged by the other involutions. A cubic over a dyadic field is tame, and a nonnormal one becomes cyclic after unramified quadratic extension. All restrictions here stay irreducible by the half-integral slope. If \(K\subseteq L\), first use the cyclic cubic result on principal units for \(K/F\) and then the imprimitive result for \(L/K\). Otherwise \(M=KL\) is cubic over \(L\), possibly nonnormal, and \(M/K\) is unramified of degree \(r\). The restricted representation over \(M\) is imprimitive by Mackey and irreducibility. We may therefore use the embedded cubic result over \(F\) and \(L\), and the imprimitive result for \(M/K\). To justify the common coefficient over \(L\) first use the cubic-step result with an arbitrary actual coefficient there. Its norm class extends to that at \(M\), which is already the class of \(D_0\) by way of \(K\). Restrict the congruence back to \(L\) using \(\lceil j_M/e(M/L)\rceil=j\), then apply the ordinary criterion with the centre. Thus the coefficient \(\beta\) is available on every side. For \(u\in U_{EL}^1\) one obtains
\[
 \Lambda_L(u)^3=\Lambda_M(u)=\Lambda_K(N_{EM/EK}u)
 =\Lambda_K(N_{EL/E}u)=\Lambda_F(N_{EL/E}u)^3
\]
by linear disjointness of \(EL\) and \(EK\) over \(E\). Indeed a ramified cubic stays totally ramified after the quadratic base extension, and in the unramified cubic case under consideration \(3\nmid r\). Cubing is injective on these values. This proves the required identity.

\proofstep{11}{Uniformizer value and full field identity}\hypertarget{proofstep:182654}{}  Local induction of epsilon factors and the unramified characters of \(\Gal(F_r/F)\) give \(w_{F_r}(R|_{W_{F_r}})=(-1)^{(r-1)n}w_F(R)^r\). Indeed the unramified induction constant is raised to the second power and equals one, while \(a_F(R)=n+2\) is odd. The untwisted one-term formula then gives \(\Lambda_r(\beta)=(-1)^{r-1}\Lambda(\beta)^r\). Central character agreement holds on \(F_r^\times\), all residue units come from \(F_r\), and the odd valuation of \(\beta\) together with the even valuations of \(F_r^\times\) generates \(\mathbf Z\). This proves the full field formula. The ordinary character on \(1+\frP_r^{h+1}\) was already fixed by the common stratum. The local equivalence of presentations in \cite[\S46.3(3), \S46.5]{BHGL2} transports the result to the chosen type coordinates. A preliminary scalar twist is handled by rank-two twist compatibility and compatibility of the determinant with the field norm on the quadratic multiplication algebra.

\proofstep{12}{Arbitrary tame restriction}\hypertarget{proofstep:183679}{} 
Let \(B/F\) be tame of ramification index \(e\). Inertia permutes
the embeddings in cycles of odd length, so \(\delta_{B/F}\)
is unramified.
First take \(B/F\) totally ramified cyclic of odd degree \(e\). The cyclic proof above applies with \(e\) in place of three. Indeed \(j_B=\lceil en/4\rceil\) satisfies \(\lceil j_B/e\rceil=j,\ \lceil2j_B/e\rceil\ge h+1\). The trace and norm estimates on \(U_B^{j_B}\) follow from the tame different and the valuations of the higher elementary symmetric terms. The invariant norm class descends by averaging since \(e\) is a unit. Its residue is determined by every tame character of \(B^\times\), and its principal part by injectivity of the \(e\)-th power on the finite two-group. The same standard ratio proof computes the embedded principal label, and invariance and odd powering give the norm formula on all principal units. No coprimality with the residue multiplicative group is required.

For a totally ramified nonnormal \(B/F\) take an unramified \(L/F\) containing the \(e\)-th roots of unity. Then \(M=BL\) is cyclic over \(L\). Through \(L\), the proved unramified and cyclic cases give the ordinary coefficient \(\beta\) and the principal label \(\Lambda\circ N_{EM/E}\). Through \(B\), first take any actual coefficient there and use the proved unramified theorem over \(B\). The norm class of that coefficient agrees with the class of \(D_0\) over \(M\), hence over \(B\), since \(M/B\) is unramified. The centre criterion over \(B\) gives the same ordinary coefficient \(\beta\). At that coefficient
\[
 \Lambda_B\circ N_{EM/EB}=\Lambda\circ N_{EM/E}
\]
on principal units. The norm on the left is onto by trace on every successive residue grade, proving the principal identity over \(B\). An initial unramified step gives it for arbitrary \(B\). This ordering of the proof is important. The primitive unramified argument above used only embedded cubic values, which were proved independently of this step.

Finally central compatibility determines the residue units. For the absolute value on \(\beta\) apply the induction formula with \(\Ind1-([B:F]-1)1-\delta_{B/F}\) against the wild rank-two input. The induction constant squared is \(\delta_{B/F}(-1)=1\). Thus the standard factor over \(B\) is the degree power times \(\delta_{B/F}(\varpi_F)^n\). The trace phase takes the degree power, \(v_{EB}\beta=-en\) is odd, and central valuations are even. This proves the displayed formula including the sign. The compact calculation depends only on the rank-two standard correspondence and the one-term odd-level formula. Every step just given works over characteristic two itself: the imprimitive trace sum uses the polynomial ring quotient described above, and the primitive projective-wild-group and cubic arguments use only local Galois theory and odd powering. There is no transfer between characteristics.
\end{proof}

\subsection{Scalar twists and interior restriction}\label{loc:scalar-twist}

We work for the moment in arbitrary rank and residue characteristic.
We use the local recursive definitions of simple characters and a
defining sequence \cite[\S\S6.3--6.5, pp.~118--121]{BushnellTypes}. For the
interior lift we use only the intersection and restriction results
\cite[\S7.1, Proposition, and \S7.7, Theorem]{BHLift}.
Put \(A=\End_F(V)\), let \(\mathfrak a\subset A\) be a hereditary order, put \(\pp=\operatorname{rad}(\mathfrak a)\), and normalize
\[
 \pp^{e_{\mathfrak a}}=\varpi_F\mathfrak a,
 \qquad U^j_{\mathfrak a}=1+\pp^j\quad(j\geq1).
\]
The integer \(e_{\mathfrak a}\) is the lattice-chain period; it need not be \(\dim_F V\). Fix an additive character \(\psi_F\) with conductor ideal \(\pp_F\), and write
\[
 \psi_b(1+X)=\psi_F(\tr_{A/F}(bX)).
\]

\begin{lemma}\label{lem:actual-shift}
Let \([\mathfrak a,n,0,\beta]\) be simple with \(\beta\notin F\), let \(\theta\in\mathcal C(\mathfrak a,\beta,\psi_F)\), and let \(\chi\) be any smooth character of \(F^\times\).

\par\noindent(\textit{1})\enspace For every \(c\in F\), the stratum
   \[
    [\mathfrak a,n_c,0,\beta+c],\qquad n_c=-v_{\mathfrak a}(\beta+c),
   \]
   is simple. Its parameter field is \(F[\beta]\), its critical exponent is \(k_0(\beta,\mathfrak a)\), and its groups \(H^j,J^j\) for \(j\geq1\), \(J^0\), and extended normalizer \(J\) are unchanged.
\par\noindent(\textit{2})\enspace For the fixed character \(\theta\), there exists \(c\in F\) such that
   \begin{equation}\label{eq:calculation-342}
\theta\,(\chi\circ\det_F)
       \in\mathcal C(\mathfrak a,\beta+c,\psi_F).
\end{equation}
   The scalar \(c\) can be constructed recursively as below. It is not asserted that every scalar representing \(\chi\) on its original upper-half unit group works. Nor is it asserted that one chosen \(c\) translates the entire set \(\mathcal C(\mathfrak a,\beta)\) after cancellation.
\par\noindent(\textit{3})\enspace Suppose \(K/F\subset A\) is tame, commutes with \(\beta\), and \(K[\beta]\) is a field whose multiplicative group normalizes \(\mathfrak a\). Put \(A_K=\End_K(V)\), \(\mathfrak a_K=\mathfrak a\cap A_K\), \(\psi_K=\psi_F\circ\Tr_{K/F}\), and \(\chi_K=\chi\circ N_{K/F}\). For \(\theta'\) in \eqref{eq:calculation-342},
   the characters on the common group \(H^1(\beta,\mathfrak a_K)\)
   satisfy
   \begin{equation}\label{eq:calculation-343}
    (\theta')_K=\theta_K(\chi_K\circ\det_K).
   \end{equation}
\end{lemma}
\begin{proof}
\proofstep{1}{The determinant on a lattice chain}\hypertarget{proofstep:189205}{} 

For a character \(\xi\) of \(F^\times\), put \(s=\operatorname{sw}(\xi)\): thus \(\xi\) is trivial on \(U_F^{s+1}\), and, when \(s>0\), nontrivial on \(U_F^s\). If \(s=0\), it is trivial on \(U_F^1\). For \(s>0\), elementary duality of the finite additive quotient gives \(d\in F\), \(v_F(d)=-s\), such that
\begin{equation}\label{eq:calculation-344}
\xi(1+x)=\psi_F(dx)\qquad(2v_F(x)>s).
\end{equation}
Indeed multiplication on \(U_F^{\lfloor s/2\rfloor+1}/U_F^{s+1}\) is addition modulo \(\pp_F^{s+1}\), and the pairing with \(\psi_F\) is nondegenerate. Nontriviality on the last quotient gives the asserted valuation. For \(s=0\) set \(d=0\).

Let \(X\in\pp^j\). Since \(X^{e_{\mathfrak a}}/\varpi_F^j\in\mathfrak a\), every eigenvalue of \(X\), in an algebraic closure, has valuation at least \(j/e_{\mathfrak a}\). Consequently the elementary symmetric coefficient \(e_i(X)\) has valuation at least \(\lceil ij/e_{\mathfrak a}\rceil\). This argument uses integrality of an element of a hereditary order; it uses neither division by \(p\) nor separability of a parameter field.

If \(2j>e_{\mathfrak a}s\), all terms with \(i\geq2\) in
\[
 \det(1+X)=1+\tr X+\sum_{i\geq2}e_i(X)
\]
lie in \(\pp_F^{s+1}\), while \(2v_F(\tr X)>s\) whenever the trace is nonzero. Equation \eqref{eq:calculation-344} therefore gives
\begin{equation}\label{eq:calculation-345}
(\xi\circ\det_F)(1+X)=\psi_d(1+X)
 \qquad\bigl(2j>e_{\mathfrak a}s\bigr).
\end{equation}
For \(s=0\) both sides are one on every \(U^j_{\mathfrak a}\), \(j\geq1\). The same estimate also shows \(\det U^j_{\mathfrak a}\subset U_F^{\lceil j/e_{\mathfrak a}\rceil}\). Equality follows by choosing a basis adapted to the lattice chain and using a diagonal matrix with one entry \(1+x\), \(v_F(x)\geq\lceil j/e_{\mathfrak a}\rceil\). In particular, \(\det U^1_{\mathfrak a}=U_F^1\).

\proofstep{2}{Scalar translation of the groups}\hypertarget{proofstep:191141}{} 

Write \(E=F[\beta]\), \(B=\End_E(V)\), \(\mathfrak b=\mathfrak a\cap B\). The critical exponent is defined, for \(E\ne F\), by
\[
 k_0(\beta,\mathfrak a)=
 \max\{k:\{x\in\mathfrak a:[\beta,x]\in\pp^k\}
                   \not\subset\mathfrak b+\pp\}.
\]
Replacing \(\beta\) by \(\beta+c\) changes neither \(E\), \(B\), nor any commutator. It therefore changes neither \(k_0\) nor the purity condition on \(\mathfrak a\). For a noncentral element \(b\) with this field and order, the definition gives \(v_{\mathfrak a}(b)\leq k_0(b,\mathfrak a)\). Hence
\[
 v_{\mathfrak a}(\beta+c)\leq k_0(\beta,\mathfrak a)<0.
\]
The translated stratum at its actual level \(n_c\) is thus simple.

For completeness, put \(r=-k_0(\beta,\mathfrak a)>0\),
\[
 h(r)=\lfloor r/2\rfloor+1,\qquad j(r)=\lfloor(r+1)/2\rfloor.
\]
If \(\beta\) is minimal, so \(r=n\), the definitions are
\begin{equation}\label{eq:calculation-346}
H^1(\beta,\mathfrak a)=U^1_{\mathfrak b}U^{h(r)}_{\mathfrak a},
 \qquad
 J^1(\beta,\mathfrak a)=U^1_{\mathfrak b}U^{j(r)}_{\mathfrak a}.
\end{equation}
For a scalar parameter, both groups are \(U^1_{\mathfrak a}\). If \(\beta\) is nonminimal, choose a simple approximation \(\gamma\) with
\[
 [\mathfrak a,n,r,\gamma]\sim[\mathfrak a,n,r,\beta],
 \qquad\beta-\gamma\in\pp^{-r}.
\]
The definitions are
\begin{equation}\label{eq:calculation-347}
H^1(\beta,\mathfrak a)=U^1_{\mathfrak b}H^{h(r)}(\gamma,\mathfrak a),
 \qquad
 J^1(\beta,\mathfrak a)=U^1_{\mathfrak b}J^{j(r)}(\gamma,\mathfrak a),
\end{equation}
with higher groups obtained by intersection with \(U^i_{\mathfrak a}\).

We prove invariance by induction along a defining sequence.

\proofstep{3}{Minimal noncentral endpoint}\hypertarget{proofstep:192867}{} First suppose that \(\beta\) is minimal and noncentral.  If \(-v_{\mathfrak a}(c)\leq r\), then \(\beta+c\) has level exactly \(r\): the opposite inequality follows from the unchanged critical exponent. It is minimal with the same centralizer, so \eqref{eq:calculation-346} is unchanged. If \(-v_{\mathfrak a}(c)>r\), then \(c\) is a scalar approximation to \(\beta+c\) at cutoff \(r\). Applying \eqref{eq:calculation-347}, whose inner scalar groups are \(U^i_{\mathfrak a}\), again gives exactly \eqref{eq:calculation-346}.

\proofstep{4}{Noncentral approximation}\hypertarget{proofstep:193374}{}  Suppose \(\gamma\notin F\). Its critical exponent satisfies \(-k_0(\gamma,\mathfrak a)>r\). By induction its translated groups are unchanged; moreover
  \[
   -v_{\mathfrak a}(\gamma+c)\geq-k_0(\gamma,\mathfrak a)>r.
  \]
  Since the difference \((\beta+c)-(\gamma+c)=\beta-\gamma\) has valuation at least \(-r\), the translated parameters have the same level and \(\gamma+c\) remains an allowed simple approximation. Formula \eqref{eq:calculation-347} is unchanged.

\proofstep{5}{Scalar approximation}\hypertarget{proofstep:193877}{}  Suppose \(\gamma=b\in F\). Then \(\delta=\beta-b\) has valuation at least \(-r\) and critical exponent \(-r\). Thus it is minimal of level exactly \(r\). Put \(b'=b+c\). If \(-v_{\mathfrak a}(b')>r\), \(b'\) is again a scalar approximation; if \(-v_{\mathfrak a}(b')\leq r\), \(\delta+b'\) is minimal of level \(r\). In both cases the group formulas reduce to \eqref{eq:calculation-346}, with \(\mathfrak b\) unchanged.

This also proves invariance of every higher \(H^i,J^i\). Since \(J^0=U_{\mathfrak b}J^1\) and \(J=\mathfrak K_{\mathfrak b}J^1\), the remaining groups are unchanged. This argument explicitly includes insertion or deletion of a final scalar step. It does not preserve a level that ceased to be the valuation of the translated parameter.

\proofstep{6}{Scalar translation of the character}\hypertarget{proofstep:194666}{} 

The character definition at a minimal noncentral endpoint of level \(r\) requires that \(\theta|U^1_{\mathfrak b}\) factor through \(\det_B\) and that
\begin{equation}\label{eq:calculation-348}
\theta|U^{h(r)}_{\mathfrak a}=\psi_\beta.
\end{equation}
At a nonminimal step with approximation \(\gamma\), it requires the same centralizer-determinant condition and the existence of a full simple character \(\phi\in\mathcal C(\mathfrak a,\gamma,\psi_F)\) such that
\begin{equation}\label{eq:calculation-349}
\theta(y)=\phi(y)\psi_{\beta-\gamma}(y),
 \qquad y\in H^{h(r)}(\gamma,\mathfrak a).
\end{equation}
This full-character form is stated directly in \cite[\S6.5, p.~121]{BushnellTypes}. Equivalently one may use the usual restricted-character definition and its local extension property. We use \eqref{eq:calculation-349}, so no additional extension theorem is being assumed in this argument.

Multiplying by \(\chi\circ\det_F\) always preserves the centralizer-determinant condition, because on \(B^\times\)
\[
 \det_F=N_{E/F}\circ\det_B.
\]
It also preserves the normalizer condition in formulations which include it explicitly: the ambient determinant character is invariant under conjugation. Thus it remains to verify \eqref{eq:calculation-348} or \eqref{eq:calculation-349}.

Again induct along a defining sequence, choosing one \(\phi\) witnessing \eqref{eq:calculation-349} at each step.

\proofstep{7}{Minimal noncentral endpoint}\hypertarget{proofstep:196098}{} First suppose that \(\beta\) is minimal and noncentral.  Put \(\ell_\chi=e_{\mathfrak a}\operatorname{sw}(\chi)\), and choose \(c\) by \eqref{eq:calculation-344}, with \(c=0\) if \(\ell_\chi=0\). If \(\ell_\chi\leq r\), the translated parameter is minimal of level \(r\), and \eqref{eq:calculation-345} gives
\[
 \theta(y)(\chi\circ\det_F)(y)
    =\psi_\beta(y)\psi_c(y)=\psi_{\beta+c}(y)
    \quad(y\in U^{h(r)}_{\mathfrak a}).
\]
This is \eqref{eq:calculation-348}. If \(\ell_\chi>r\), the translated parameter has scalar approximation \(c\) at cutoff \(r\). The determinant character \(\chi\circ\det_F\) is itself in \(\mathcal C(\mathfrak a,c,\psi_F)\): this follows from \eqref{eq:calculation-345} at the scalar level \(\ell_\chi\) and the scalar centralizer-determinant condition. Therefore \eqref{eq:calculation-348} for \(\theta\) is exactly \eqref{eq:calculation-349} for \(\theta(\chi\circ\det_F)\), with scalar approximating character \(\chi\circ\det_F\).

\proofstep{8}{Noncentral approximation}\hypertarget{proofstep:197047}{}  Suppose \(\gamma\notin F\). We apply the inductive assertion to the character \(\phi\) in \eqref{eq:calculation-349}. It provides \(c\) and
\[
 \phi'=\phi(\chi\circ\det_F)
       \in\mathcal C(\mathfrak a,\gamma+c,\psi_F).
\]
By group invariance above the translated approximation has level greater than \(r\), and all groups in \eqref{eq:calculation-349} are unchanged. Multiplying \eqref{eq:calculation-349} by the determinant character gives
\[
 \theta'(y)=\phi'(y)
       \psi_{(\beta+c)-(\gamma+c)}(y),
\]
which is precisely the required recursive equation.

\proofstep{9}{Scalar approximation and cancellation}\hypertarget{proofstep:197657}{}  Suppose \(\gamma=b\in F\). The full character \(\phi\) is \(\omega\circ\det_F\) on \(U^1_{\mathfrak a}\), for a character \(\omega\) of \(U_F^1\); extend it to \(F^\times\) arbitrarily. Put \(\delta=\beta-b\), minimal of level \(r\), by the scalar approximation argument above. The actual identity \eqref{eq:calculation-349} is
\begin{equation}\label{eq:calculation-350}
\theta(y)=(\omega\circ\det_F)(y)\psi_\delta(y),
 \qquad y\in U^{h(r)}_{\mathfrak a}.
\end{equation}
Apply \eqref{eq:calculation-344}--\eqref{eq:calculation-345} to the residual character \(\omega\chi\). Choose its scalar parameter \(b'\), and put
\[
 \ell_{\omega\chi}=e_{\mathfrak a}\operatorname{sw}(\omega\chi),
 \qquad c=b'-b,\qquad\beta'=\beta+c=\delta+b'.
\]
If the residual character is trivial on \(U_F^1\), take \(b'=0\). If \(\ell_{\omega\chi}>r\), then \(b'\) is a scalar approximation to \(\beta'\), and \((\omega\chi)\circ\det_F\in\mathcal C(\mathfrak a,b',\psi_F)\). Multiplication of \eqref{eq:calculation-350} by \(\chi\circ\det_F\) proves \eqref{eq:calculation-349} for \(\beta'\). If \(\ell_{\omega\chi}\leq r\), the new parameter \(\beta'\) is minimal of level \(r\). Since \(2h(r)>r\geq\ell_{\omega\chi}\), \eqref{eq:calculation-345} gives on the entire group in \eqref{eq:calculation-350}
\[
 (\omega\chi)\circ\det_F=\psi_{b'}.
\]
Consequently \(\theta'=\psi_{\delta+b'}\) there, as required by \eqref{eq:calculation-348}. This proves the cancellation case, including equality \(\ell_{\omega\chi}=r\).

These cases complete the induction and prove \eqref{eq:calculation-342}. For a scalar-only original parameter, the same argument reduces to choosing a scalar parameter for \(\omega\chi\); a residual character trivial on \(U_F^1\) gives the trivial simple character. Its groups are \(U^1_{\mathfrak a}\), \(U_{\mathfrak a}\), and \(\mathfrak K_{\mathfrak a}\), as before.

\proofstep{10}{Interior restriction}\hypertarget{proofstep:199588}{} 
The field identity \(K[\beta+c]=K[\beta]\) preserves every hypothesis of \cite[\S7.1 and \S7.7]{BHLift}. Those local results give, for both parameters,
\[
 H^1(\beta,\mathfrak a)\cap A_K^\times
      =H^1(\beta,\mathfrak a_K),
 \qquad
 H^1(\beta+c,\mathfrak a)\cap A_K^\times
      =H^1(\beta+c,\mathfrak a_K).
\]
The ambient groups on the left are equal by the group calculation, so the actual interior groups on the right are equal. We apply the group proof above separately over \(K\) to obtain invariance of the lower groups \(J^1,J^0,J\); if \(\beta\in K\), these are the scalar groups throughout. No additional assertion about intersection of extended normalizers is needed. No identification of level integers belonging to two differently normalized orders is required.

Now restrict the character in \eqref{eq:calculation-342}. For \(g\in\GL_K(V)\), elementary linear algebra gives
\[
 \det_F g=N_{K/F}(\det_Kg).
\]
Therefore
\[
 \theta'|H^1_K
  =\theta_K\,(\chi\circ N_{K/F}\circ\det_K),
\]
which is \eqref{eq:calculation-343}. \cite[\S7.7]{BHLift} proves that this restricted character is simple for \(\psi_K=\psi_F\circ\Tr_{K/F}\). This proves interior compatibility after arbitrary cancellation; it does not presume that an independently chosen upper-half parameter for \(\chi_K\) realizes the twist.
\end{proof}

\begin{remark}
Let \(F=\mathbf Q_2\), \(E=F(\sqrt2)\), and use the period-two order from the lattice chain \(\pp_E^i\) in \(V=E\), with matrices written in the basis \((1,\sqrt2)\). Put
\[
 \alpha=(\sqrt2)^{-1},\qquad b=1/16,\qquad\beta=b+\alpha.
\]
Then \(\alpha\) is minimal of order-level one and \(k_0(\beta,\mathfrak a)=-1\). Choose \(\psi_F\) with conductor \(2\mathbf Z_2\) and \(\psi_F(1/2)=i\). Define \(\omega\) by
\[
 \omega(2)=\omega(-1)=1,\qquad
 \omega(5)=\exp(2\pi i\,3/8).
\]
It has Swan conductor four, and
\[
 \omega(1+x)=\psi_F(bx)\quad(v_2(x)\geq3).
\]
This is checked on \(1,9,17,25\) modulo \(32\): the latter three are \(5^6,5^4,5^2\), respectively. Thus
\[
 \theta=(\omega\circ\det_F)\psi_\alpha
       \in\mathcal C(\mathfrak a,\beta,\psi_F).
\]
Take \(\chi=\omega^{-1}\). Both \(-b\) and
\[
 c=-b+1/4
\]
represent \(\chi\) on its required upper-half group: the difference \(x/4\) lies in \(2\mathbf Z_2\) when \(v_2(x)\geq3\). But the latter choice gives \(\beta+c=\alpha+1/4\), of order-level four. For
\[
 g=1+\diag(4,0)\in U^3_{\mathfrak a},
\]
one has \(\theta(g)\chi(\det g)=\psi_\alpha(g)=1\), whereas
\[
 \psi_{\beta+c}(g)=\psi_F(1)=-1.
\]
The defining upper-half condition for a simple character of \(\beta+c\) therefore fails. Choosing \(c\) from the residual scalar character, by the recursion, instead gives \(c=-b\) and the correct simple character \(\psi_\alpha\).

\end{remark}

\subsection{The two unramified pair reductions}
\label{loc:two-reductions}
\begin{proposition}[Unramified reduction of quadratic pair factors]
Let \(A\) be a quadratic Weil test. In the unramified quartic
construction put \(L=F_4\), \(\xi=\nu_4\Xi\), and in the
unramified quadratic construction put \(K=F_2\),
\(\rho=\rec_{2,K}(\Pi)\). Then
\[
 \eps_F(s,\Ind_{L/F}\xi\otimes A,\psi_F)
 =\varepsilon_L(s,\xi\otimes A|_{W_L},\psi_L),
\]
\[
 \eps_F(s,\Ind_{K/F}\rho\otimes A,\psi_F)
 =\eps_K(s,\rho\otimes A|_{W_K},\psi_K).
\]
\end{proposition}

\begin{proof}
By the projection formula the two representations to be
induced have dimensions two and four. In each unramified
extension the permutation representation is self-dual with
unramified determinant, so its induction constant has square
one by duality. Both formulas follow from
Lemma~\ref{lem:local-factor-covariance}, with the trace lifts
of \(\psi_F\). Here
\(\nu_2=1\).
\end{proof}

The corresponding compact reductions are proved in
Theorems~\ref{rev-unr-exhaustion} and~\ref{rev-period-complete}
in characteristic two, and in Theorem~\ref{thm:mixunr} in mixed
characteristic. We indicate where the individual signs and the
interior labels enter these comparisons.

For a test induced from the unramified quadratic
field, Mackey gives two norm pullbacks, so two standard identities
suffice. Otherwise at positive odd minimum use
Proposition~\ref{prop:tamelabel}, restoring the scalar translate
by Lemma~\ref{lem:actual-shift}. In the second formula the interior quadratic pair is compared by
Corollary~\ref{cor:local-quadratic-pairs} in characteristic two
and by the quadratic case of Theorem~\ref{thm:constituents} in
mixed characteristic.
In the first row the two field-unit arguments \(1-X/\alpha\)
and \(1-\alpha/X\) of the respective depth ranges take precisely
the norm values, also at the first unit grade. For a higher
half-integral test the unramified restriction of the standard
constant contributes \(-1\) by odd conductor, and the endpoint
of valuation one contributes \(\nu_4(g(\alpha))=-1\). For a
higher integral test both signs are one. At even equal level
both middle sums in Lemma~\ref{calc:255yd} are needed,
including a proper residue subfield.

In the mixed-characteristic inverse of
Proposition~\ref{calcs:C3.42}, at a rational
leading square take the rational companion through the ordinary
cutoff. On its field \(L\) divide the actual interior label by
\[
             (-1)^{v_L(\cdot)}(\lambda_0\circ N_{L/E}).
\]
When the regular remainder is tame of the form
\(\eta\circ N_{L/K}\), Proposition~\ref{prop:tamelabel}
identifies the interior parameter with
\(T_0|_{W_K}\otimes\eta\), including its valuation label.
A positive-depth remainder uses the successive scalar digits of
that inverse. At integral minimum the centralizer character is
read by division by the nonzero trace of the normalized outer
action. Thus the inverse retains the finite cuspidal label as
well as the principal part.

\chapter{The correspondence in odd residue characteristic}\label{ch:odd-residue}

In odd residue characteristic the quartic correspondence can be
constructed over $F$ in the same way in both characteristics.
The question is which correction to the inducing character gives
the required local factors. Section~\ref{loc:odd-construction} treats
the construction and separates the regular leading orbit from a
repeated quadratic orbit. In \S\ref{loc:signed-quadratic} we complete
the comparison in the latter case and prove Theorem~\ref{thm:oddnative}.

\section{The quartic construction in odd residue characteristic}\label{loc:odd-construction}\runningguide{Part \thepart\quad\S\thesection\qquad The quartic construction in odd residue characteristic}

\subsection{Construction from the leading orbit}
\label{sec:oddlocal}

Suppose the residue characteristic \(p\) of \(F\) is odd.
We construct the map of Proposition~\ref{prop:oddres}. The operations
in this section take place in the valuation ring, its residue field and
tame extensions. The divisions by two and four are valid also for
\(F=k((T))\) with \(p\) odd.
Write $\varpi=T$, take $\psi=\psi_F$ trivial on $\pp_F$ and
nontrivial on $\OO_F$, and use its trace lifts. Write
$\lambda_{K/F}=\lambda_{K/F}(\psi_F)$. In the
calculations $\pi$ in a power or a coefficient also denotes
$\varpi$. Hermitian pairings in the finite unitary models below
are linear in the second variable.

\subsubsection{The leading character}

\begin{proposition}[The leading-character alternatives in odd residue characteristic]
In odd residue characteristic, a positive minimum quartic depth
\(D=m/e\) in lowest terms has \(e\in\{1,2,4\}\).
The orbit of a last-group character has size \(d=2\) or \(4\);
its stabilizer field has ramification index \(e\) and residue
degree \(d/e\). On the compact side, the least-depth leading
map is invertible and its normalized \(e\)-th power is primary.
The resulting alternatives are four distinct leading characters
or a quadratic leading character of multiplicity two; the latter
does not occur at \(e=4\), and its nilpotent part is retained.
\end{proposition}

\begin{proof}
At positive minimum depth write $D=m/e$ in lowest terms. The
identity $4D=\Sw$ gives $e=1,2,4$. On the Weil side write $d$
for the size of the orbit of a character on the last upper group.
Its eigenspace has dimension $4/d$. On its stabilizer the determinant
of this space, raised to an inverse of $4/d$ modulo $p$, extends
the character. Indeed the last group has elementary abelian image.
If $d=1$ we can lower the depth by a scalar twist. Thus $d=2$ or $4$.

To calculate the tame inertia orbit, pass to a tame normal field
of ramification degree $a$ over which the top characters are
defined, enlarging the residue field so that $\rho^a=\varpi$.
The leading frequency of a character is $\rho^{-aD}c$, with
$\bar c\ne0$. Inertia multiplies the residue digit by
$\zeta^{-aD}$ for $\zeta\in\mu_a$. This orbit has size $e$.
The stabilizer field has ramification index $e$ and residue
degree $d/e$. In particular a two-dimensional character space
occurs only over a quadratic field $E$.

On the linear side take the chain of a fundamental stratum of least
depth, with the scalar part removed. Its leading map $A$ shifts
the graded lattice by $-m$. The degree-zero operator
$B=\varpi^m A^e$ is primary. Here is the reason for the primary
condition. If two relatively prime factors occur, split the graded
space by the corresponding idempotent, which commutes with $A$.
Lift the two blocks to a decomposition of the lattice chain and
write $N$ for the upper off-diagonal subgroup. The commutator with
$A$ on opposite rectangular blocks is nonsingular at the paired
grades. Indeed its kernel intertwines the two actions of $B$ and
so is zero, and the assertion on the opposite block follows by
trace duality. Starting with a vector of the given character at
grade $m$, successively conjugate by the lower block at grade
$m-l$, for $l=m-1,\ldots,1$. At each step that pairing kills
the chosen upper character at grade $l$. This gives a vector fixed
by $N\cap U^1$.

Choose an opposite functional with value one on the vector by
compact averaging. A nonzero coefficient at $n(Z)\in N$ forces
the two dual lattice cosets to intersect. Applying the lifted
idempotent polynomial at the two points of intersection gives
\[
 P'_{11}Z-ZP_{22}=P_{12}-P'_{12}.
\]
On the left the operator is the identity modulo maps raising
the grade. The right side has positive grade. Thus the coefficient
on $N$ is the indicator of $N\cap U^1$. Its integral contradicts
vanishing of the proper Jacquet module. This proves the assertion.

A nilpotent leading map admits homogeneous bases adapted to its
kernel filtration. A sufficiently small perturbation of the weights
in filtration order then lowers the depth. A rational primary root
when $e=1$ is excluded by subtracting a scalar and applying the
same observation. The remaining alternatives are as follows.
If $e=1$, the residue is an irreducible quartic for $d=4$
and the square of an irreducible quadratic for $d=2$.
If $e=2$, a layer has quadratic residue for $d=4$
and a repeated rational square for $d=2$.
If $e=4$, the layers are one-dimensional for $d=4$,
whereas $d=2$ is impossible.
The layer dimensions agree because the leading map is invertible
and $(e,m)=1$. In the repeated cases we retain the nilpotent part.
For the passage to the chain of denominator $e$ and the integral
dual-coset calculation see Proposition~\ref{calcs:B1.11}.
\end{proof}

\subsubsection{The finite factor at depth zero}
\label{sec:finite-odd}

Let $K/F$ be unramified quartic and let $\Xi$ be the compact
character. Match it with $\Ind_{K/F}((-1)^{v_K}\Xi)$.
The unramified sign gives the correct determinant. For tame
scalar tests the Whittaker equation reduces to the finite
cuspidal-by-character sum. For a positive scalar depth the
ordinary projection leaves the scalar Gauss integral with its
fourth power and the value of the central character,
as in Proposition~\ref{calcs:B1.1}.

We give the sign argument for a quadratic residue test since one
can lose precisely this sign by passing to even extensions. Write
$k_a/k$ for the extension of degree $a$, and let $\Psi$ be induced by
$\psi$. For characters $\alpha$ of $k_4^\times$ and $\beta$ of
$k_2^\times$ put
\[
 B(\alpha,\beta)=q^{-4}\prod_{j=0}^1
 \sum_{x\in k_4^\times}\alpha^{-1}(x)
 \beta^{q^j}(\Nm_{4/2}x)\Psi(\Tr_{4/1}x).
\]
Let $M(\alpha,\beta)=q^{-4}\Gamma(\pi_\alpha\times\sigma_\beta,\Psi)$
in the finite Shahidi convention of \cite{SZ23}, before dualizing
the second argument. Include nonregular characters, using the generic
constituent of the indicated cuspidal support.

\begin{lemma}\label{lem:power-sums}
Suppose $a_d=\sum_j n_j z_j^d$, $d\ge1$, with $n_j\in\Z$ and
distinct $z_j\in\C^\times$. If $|a_d|=1$ for all $d$, then
$a_d=\epsilon z^d$ with $\epsilon=\pm1$.
\end{lemma}
\begin{proof}
After discarding zero coefficients, independence of exponential
sequences gives
\[
 \sum_{i,j}n_i n_j[z_i\overline z_j]=[1]
 \quad\text{in }\Z[\C^\times].
\]
For \(R=\max_j|z_j|\), the coefficient of \([R^2]\) is
\(\sum_{|z_j|=R}n_j^2>0\), since equality forces \(z_i=z_j\).
The same holds at the least modulus. Both moduli must therefore
be one, and the coefficient of \([1]\) gives \(\sum n_j^2=1\).
\end{proof}

\begin{proposition}\label{prop:finite-odd}
For all the above characters $M(\alpha,\beta)=B(\alpha,\beta)$.
\end{proposition}

\begin{proof}
We apply the finite calculation of Proposition~\ref{calcs:A3.2} with $n=4$
and the character conventions above. Its sign is positive since
$(-1)^4=1$ and $\beta(-1)^4=1$. For the passage to the local integral see
Proposition~\ref{calcs:A3.3}.
\end{proof}

\begin{corollary}[Signed pair factors for the depth-zero quartic construction]
For regular depth-zero labels, the compact quartic construction
has the arithmetic signed quadratic pair factor. At positive
test depth, its comparison reduces to the integral with four
scalar slots and the central character evaluated at the test norm.
\end{corollary}

\begin{proof}
For regular labels the level-zero integral with the dual test gives
exactly $M$ in this normalization. The two central signs cancel.
On the arithmetic side restriction of the quadratic induction to
$K$ gives the two norm characters in $B$. This proves the comparison
without using preservation of pair factors by a previously assigned
quartic correspondence. For a positive-depth test the reduction
uses the nilpotent companion of $W^4$ in the dual integral.
The upper and lower projections remove the nonconstant terms
of the quartic matrix coefficient. The surviving integral is the
one with four scalar slots, with the central value evaluated at the
test norm, as in Propositions~\ref{calcs:A3.4} and~\ref{calcs:A3.5}.
\end{proof}

\subsubsection{Four distinct leading characters}

\begin{proposition}[The regular quartic construction and its correction]
Let \(K/F\) have degree four and ramification index \(e\),
and let \(v_K(\beta)=-m\) with \(m>0\), \((m,e)=1\), and
\(\overline{\varpi^m\beta^e}\) generating the residue
extension. For a compact field label \(\Xi\), the regular
construction corresponds to
\(\Ind_{W_K}^{W_F}(\Xi\nu)\), where the
tame correction is uniquely specified as follows.
If \(e=1\), use the compact label for the parity-normalized
Weil action at even level. With \(\chi_k\) the residue quadratic
character, the correction is
\[
 \nu(x)=(-1)^{v_K(x)}
 \begin{cases}
  1,&m\text{ odd},\\
  \chi_k\bigl(N_{k_4/k}(\overline{x\varpi^{-v_K(x)}})\bigr),
     &m\text{ even}.
 \end{cases}
\]
If \(e=2\), it is determined by
\[
 \nu|_{K_0^\times}=\omega_{K/K_0},\qquad
 \nu(\beta)=\lambda_{K/K_0}(\psi_{K_0}).
\]
If \(e=4\), it is determined by
\[
 \nu|_{F^\times}=\det\Ind_{W_K}^{W_F}1,\qquad
 \nu(\beta)=\lambda_{K/F}(\psi_F).
\]
The top character recovers the inducing field and line, giving
the inverse. The construction preserves the signed scalar and
quadratic pair factors, including even middle grades and
nongeneric projection dimensions.
\end{proposition}

\begin{proof}
In this regular case of the preceding classification, a lift of the leading map generates
a quartic field. Indeed the terms of smallest grade in a
polynomial of degree at most three in the lift give an invertible
shift times a nonzero polynomial of degree $<4/e$ in the normalized
$e$-th power on a layer. This map is invertible by the residue
degree condition.

Write $K_0$ for the maximal unramified subfield of $K/F$.
Choose $\rho$ with $\rho^e=\varpi c$ for a Teichm\"uller unit $c$
in $K_0$, and let $\beta_0=c'\rho^{-m}$ be the leading monomial.
The order of $\Ad(\beta_0)$ divides $e(q^{4/e}-1)$, prime to $p$.
Averaging on the ideal-chain order gives a grade-preserving
projection onto $K$. On its kernel $1-\Ad(\beta_0)$ has an integral
inverse, obtained by summing its powers with coefficients linear
in the exponent and dividing by the order. Consequently a
perturbation of relative grade $a>0$ can be conjugated into $K$
modulo relative grade $a+1$ by $1+\frP^a$. Iteration
converges. Applied to the ordinary character at
$b=\lfloor m/2\rfloor+1$ the first conjugation has grade $m+1-b$.
This includes grade $m/2$ if $m$ is even. This argument proves
conjugacy for all three possible $e$ at once.

Write $\Xi$ for the field character in the compact normalization.
For odd $m$ extend by the ordinary character at $\beta$ on
$1+\frP^b$. For even $m=2j$ one has $e=1$.
On $1+\pp_K^j$ choose $A$ by
\[
 \Xi(1+Z)=\psi_K\big(\varpi^{-m}A(Z-Z^2/2)\big).
\]
The truncation is valid since $3j\ge m+1$. On
$\mathcal V=M_4(k)/k_4$ the form
$\langle Y,Z\rangle=\tr(\bar A[Y,Z])$
is symplectic, since the centralizer before taking the quotient
is exactly $k_4$. For Weyl operators with multiplier
$\Psi(\langle Y,Z\rangle/2)$ and the corresponding Weil operators
$W$, the type is
\[
\begin{aligned}
 \Lambda(1+Z)&=\psi(\tr(\varpi^{-m}A(Z-Z^2/2)))
                    T_{\mathcal V}(\overline{\varpi^{-j}Z}),\\
 \Lambda(a)&=\Xi(a)W(\Ad(\overline{a\varpi^{-v_K(a)}})),\quad a\in K^\times.
\end{aligned}
\]
The commutator term in the truncated product gives exactly the
multiplier of the Weyl operators. This also specifies the action
of units with residue in a proper subfield.

The arithmetic representation is $\Ind_{W_K}^{W_F}(\Xi\nu)$.
We check that the conditions on $\nu$ in the statement
are compatible and determine it on the whole field.
For $e=4$ put $\rho^4=t_0$. The discriminant character
$\Delta$ corresponds to $-t_0$, so $\Delta(t_0)=1$.
Since $\lambda_{K/F}^2=\Delta(-1)$ the fourth power condition is
satisfied. The class of $\beta$ generates the quotient by
$F^\times U_K^1$, proving uniqueness. For $e=2$ the corresponding
quotient over $K_0$ has order two and
$\beta^2\equiv-\Nm_{K/K_0}\beta\bmod U_K^1$.
The square condition follows from the same duality. For $e=1$
the determinant of the four-cycle gives the uniformizer sign.
At even level the action just displayed uses precisely the label
$\Xi_4$ of \eqref{eq:calculation-24}. For a regular residue unit
$a$ the off-field part of the quadratic Fourier sum has trace one,
whereas the implementing operator has trace
$-\chi_k(N_{k_4/k}a)$ by \eqref{eq:calculation-26}. Dividing
by the induction constant $-1$ at this scale leaves the unit
character in \eqref{eq:calculation-25}. This character is trivial
on ground units by the fourth power and can be nontrivial on
regular units. Thus it cannot be dropped for this compact label.
Conjugate frequencies are distinct by the residue degree and the
prime-to-$e$ valuation. The top character thus recovers its field
and the inducing line. Removing $\nu$ and using the conjugacy
argument above gives the inverse.

We describe the signed calculation. At odd level the scalar
ordinary shell and its dual have the same multiplicative
volume. Their quotient at the centre is
$\Xi(\beta)^{-1}\psi_K(\beta)$, in agreement with induction of
the corrected character. For quadratic tests write $X$ for the
negative test coefficient and $g,f$ for the polynomials of $X$
and $\beta$. For a lower test, after moving its scalar part, the
two endpoints are $g(\beta)$ and $f(X)$. The two consecutive
polynomial divisions in \eqref{eq:short-block} give the numerator
$\psi(2\Tr_{K/F}\beta-4\Tr_{H/F}X)$ and the inverse field
values $\Xi(g(\beta))^{-1}$ and $\Lambda_H(f(X))^{-1}$.
Here $H$ is the quadratic test field. Above the source depth
divide by the scalar comparison for the test, as in
\eqref{eq:short-high}. On the arithmetic side the two norms
are precisely the norms of $\beta-X$ in the two directions
of $K\otimes_F H$. At equality for $e=2$ the two residual
corrections are evaluated at $1-w/u$ and
$\Nm_{k_2/k}(1-w/u)$, where $u$ is the nonscalar normalized
square and $w$ the ground square of the test. The quadratic
residue characters agree under this norm. Hence the corrections
cancel, also when the two ramified quadratic fields differ.

For the even middle grade let $\mathcal L$ be a Lagrangian,
$v$ its fixed unit vector and $d$ the symplectic operator induced
by a field unit. Write $H_0$ for a basis of
$\mathcal L\cap d^{-1}\mathcal L$ of codimension $r$.
Complete $H_0,dH_0$ to bases of $\mathcal L$ by $B,P$ respectively.
With $\chi_2$ the residue quadratic character and
$\gamma=q^{-1/2}\sum_x\Psi(x^2/2)$, the required coefficient is
\[
 (v,W(d)v)=q^{-r/2}\gamma^{-r}
  \chi_2\!\left(\det[B,H_0]\det[P,dH_0]
                     \det(\langle P_i,dB_j\rangle)_{ij}\right).
\]
Indeed in the Schr\"odinger model a change of basis contributes
its determinant character. Factoring $d$ by the two stabilizers
of $\mathcal L$ reduces the calculation to Fourier transform in
$r$ coordinates. Its value at zero gives the displayed power of
$q$ and the Weil index. Changes of completing bases change the
discriminant by a square. In particular this calculation is valid
when $r$ is smaller than its generic value. The evaluation of the
two projections with this coefficient and the associated Tate
integrals at even level is given in
Proposition~\ref{calcs:B1.7}. The two residue corrections on the
resultant cancel each other there, leaving the quadratic sums
to match the projection. The other levels use
Propositions~\ref{calcs:B1.6}, \ref{calcs:B1.9}
and~\ref{calcs:B1.10}, with the common conjugacy argument of
Lemma~\ref{calcs:B1.5}.
\end{proof}

\subsubsection{A quadratic leading character of multiplicity two}
\label{sec:odd-repeated}

\begin{lemma}[Reduction of a repeated quadratic leading character]
For a quadratic leading character of multiplicity two in odd
residue characteristic, induction from its stabilizer \(W_E\)
and projection to the chosen two-dimensional character space
are inverse. That space is \(\mu S\), with \(S\)
irreducible of smaller depth, and a different extension \(\mu\)
changes the two factors by inverse lower characters.
On compact types, successive conjugation removes the
antilinear summand and leaves the corresponding \(E\)-linear
block, including a nonzero nilpotent part of its leading matrix.
\end{lemma}

\begin{proof}
Write $E/F$ for the stabilizer field, $\sigma$ for its involution,
$\rho$ for a prime element of $E$ and $m$ for the depth over $E$.
Choose one of the two leading characters. The corresponding
two-dimensional space is irreducible over $W_E$, since the sum of
the two translates of any proper invariant subspace would contradict
irreducibility. Conversely the two spaces are distinguished by the
last ramification group. Thus induction and projection to the chosen
space are inverse. We can write the space as $\mu S$, where $\mu$
extends the leading character and $S$ is irreducible of depth
less than $m$. Changing the extension multiplies $\mu$ and $S$ by
mutually inverse lower characters. In particular we may take $S$
of least scalar depth.

Here is the corresponding operation on compact types. We include
the normalization of the algebra map because it influences the
sign of the answer. Put $r=\lceil m/2\rceil$, $b=m+1-r$ and
$\mathcal M=M_2(\OO_E)$. We use the lattice chain $\rho^j\OO_E^2$
and its filtration $\frP^l$ on the endomorphism algebra. Then
\[
 \frP^l=\rho^l\mathcal M\oplus\rho^l\mathcal M\sigma .
\]
Indeed, in the ramified case take $\rho^\sigma=-\rho$ and apply
a map to $v$ and $\rho v$ for each coordinate vector $v$.
Addition and subtraction isolate the two summands since $2$ is
a unit. In the unramified case use a unit whose two residues differ.
At grade $b$ the character is given by the trace pairing with
$\rho^{-m}Z$, where
\[
  Z\in\mathcal M/\rho^r\mathcal M,\qquad
  \bar Z=aI+N,\quad N^2=0 .
\]
In the unramified case $a\notin k_F$. In the ramified case $m$
is odd and the chosen root determines $a\ne0$. We must allow
$N\ne0$. In obtaining this form the linear equation on the
antilinear summand has invertible scalar part, the difference of
the conjugate leading digits, plus a nilpotent operator. Successive
conjugation therefore removes that summand. In the ramified case
the square with reduction $a^2I+D$, $D^2=0$, has the prescribed
root $aI+D/(2a)$ on reduction. The derivative $X\mapsto
(aI+D/(2a))X+X(aI+D/(2a))$ is invertible, giving the successive
lifts in this case also.
\end{proof}

\begin{lemma}\label{lem:odd-hecke}
For a fixed orientation the above types give a bijection with
the corresponding representations of $\GL_2(E)$, preserving
supercuspidality. On a positive Cartan step of distance $l>0$
the outer kernel corresponding to the inner kernel of value one
has value
\[
 \begin{cases}
 q^{-l},& E/F\text{ unramified},\ m\text{ odd},\\
 q^{1-l}K_*,& E/F\text{ unramified},\ m\text{ even},\\
 q^{-l/2},& E/F\text{ ramified}.
 \end{cases}
\]
Here $K_*$ is the projection and inclusion between the invariant
spaces of the two opposite off-diagonal lines in the finite
Heisenberg representation, in the normalization of
Proposition~\ref{calcs:B2.4}, \ref{calcs:B2.6}.
\end{lemma}
\begin{proof}
Take all the indices $Z$ at once. For source and target $Z_s,Z_t$
the support condition for $g\in\GL_2(E)$ is
\begin{equation}\label{eq:short-hecke}
 (Z_t+\rho^r\mathcal M)\cap
 g(Z_s+\rho^r\mathcal M)g^{-1}\ne\varnothing .
\end{equation}
Indeed duality turns agreement on the intersection of the two
lattices into membership of the difference in the sum of their
annihilators. For the outer group first apply this argument to
the unscaled coefficients. Conjugate a common coefficient into
the linear part on both sides by the successive eliminations just
described. The oriented field is recovered from it by lifting
the residue field in the unramified case, or by the prescribed
square root in the ramified case. The resulting intertwiner
centralizes $E$. Restriction to the linear part gives
\eqref{eq:short-hecke}. The converse is immediate at odd level.
At even level the commutator pairing on the antilinear quotient
at grade $m/2$ is perfect by the same invertible linear equation.
For $g=\diag(\rho^l,1)$ the two reductions are
respectively lower and upper triangular. Their nilpotent terms
act along the isotropic lines killed by the projections. The
diagonal actions agree, leaving just $K_*$. Changes of integral
basis act by the Weil operators of the same pairing.

To check multiplication put $a_*=\diag(\rho,1)$.
A common matrix $C$ in \eqref{eq:short-hecke} supplies all
intermediate indices $a_*^{-j}Ca_*^j$ along a segment.
Each entry stays integral by monotonicity of its valuation.
The two off-diagonal congruences are
$Z_{t,12}=\rho^l Z_{s,12}$ and $Z_{s,21}=\rho^l Z_{t,21}$
modulo $\rho^r$. They compose, giving the single forward coset.
For a step and its reverse the supporting representatives
are lower linear shears $x=1+\rho^{b-1}z E_{21}$. Indeed the
linear lower entry loses one grade and the antilinear part must
still satisfy the compact bound by centralizer support. Both
endpoint reductions are lower triangular with equal diagonal
entries. Hence $x$ fixes each index modulo $\rho^r$, even when
$b=r=1$, since $E_{21}$ commutes with these reductions.
An intertwiner at $x$ between distinct indices must therefore
vanish. For equal indices the coefficient at $x$ is
$|k_E|\chi_{Z_c}(a_*^{-1}xa_*)$, where $Z_c$ is the middle
index. Indeed at odd level the outer coset has $|k_E|^2$ terms
and the two factors $|k_E|^{-1/2}$ give $|k_E|$ after summation.
At even level evaluation on the invariant lines gives the same
coefficient by finite Fourier orthogonality
Proposition~\ref{calcs:B2.7}--\ref{calcs:B2.8}. In particular the middle character
survives. The opposite product follows by interchanging the two
coordinates and translating by $\rho I$. This verifies the
relations, since a word in unit changes and the two steps reduces
by the forward and reverse products. The resulting isomorphism
of the two algebras gives the assertion by the type idempotents.
Support is compact modulo the centre on one side precisely when
it is so on the other, since $E^\times/F^\times$ is compact.
\end{proof}

\subsubsection{The correcting character and the matching test}

\begin{proposition}[The correction and matching factor for repeated quadratic data]
Let \(\pi_2\) be the inner partner of \(\Pi\) in
Lemma~\ref{lem:odd-hecke}. The corrected parameter of
\eqref{eq:short-odd-ind} is independent of the chosen
uniformizer and lower perturbations. It has the determinant
and signed scalar factors of \(\Pi\), and its signed
quadratic tests agree with the compact calculation.
For a matching test of positive inner depth, the common
factor is \eqref{eq:short-match}; in the notation of that
formula the pair Swan is \(4(m+t)/e\). At inner depth
zero the common factor is the indicated finite cuspidal sum.
\end{proposition}

\begin{proof}
Here inner depth for a matching test means the depth $t$ after
the matching twist, including its lower perturbation. Let
$\pi_2$ be the inner partner of $\Pi$ in
Lemma~\ref{lem:odd-hecke}, and put $\eta=\omega_{E/F}$. The rule is
\begin{equation}\label{eq:short-odd-ind}
 V=\Ind_{W_E}^{W_F}\rec_{2,E}
        \bigl(\pi_2\otimes(\alpha_E\circ\det_E)\bigr),\qquad
 \alpha_E=\begin{cases}
 (-1)^{v_E},&E/F\text{ unramified},\\
 \xi^{-1},&E/F\text{ ramified}.
 \end{cases}
\end{equation}
In the ramified case write the opposite top coefficient as
$\rho^{-m}u_-$ and let $\chi_2$ denote the residue quadratic
character. Let $\xi$ be tame with residue character $\chi_2$.
For $x=\xi(\rho)$, $\epsilon=\eta(-1)$, the rank-two shell
at the opposite coefficient imposes
\[
 x^2=\epsilon,\qquad x^{-m}\chi_2(\bar u_-)=\lambda_{E/F}.
\]
In fact the Tate shell has the additional multiplier
$\lambda_{E/F}\xi(\rho^{-m}u_-)^{-1}$ relative to the compact
shell. Since $m$ is odd, the unique solution is
$x=\epsilon^{(1-m)/2}\chi_2(\bar u_-)/\lambda_{E/F}$.
It transforms by the residue quadratic character when $\rho$
is multiplied by a ground unit. Lower perturbations do not
affect $\bar u_-$. This proves independence of both choices.

For the scalar test the induction multiplier is
$\lambda_{E/F}^2=\eta(-1)$, and for the quadratic test it is
$\lambda_{E/F}^4=1$. On ground scalars the inner determinant
twist is trivial because $\alpha_E^2|_{F^\times}=1$.
The normalizer action therefore gives the determinant of $V$.
The ordinary shells on the two sides at a scalar of depth below
the outer depth have equal normalized volume. For instance, at
ramified outer level $m=2r-1$ the two products of determinant
and measure are $q^{4m+4-8r}$ and $q^{2m+2-4r}$. Both are one.
Above the outer depth the pure scalar quotient is given by
quadratic induction. The resulting comparisons, including
nonmatching quadratic tests, are Proposition~\ref{calcs:B2.5}, \ref{calcs:B2.8}--\ref{calcs:B2.10},
\ref{calcs:B2.18}--\ref{calcs:B2.19}. For a matching irreducible test its two
leading lines are interchanged and its stabilizer equals $W_E$.
Write $\pi_2=\pi_{2,0}\otimes(\mu\circ\det_E)$ with
$\pi_{2,0}$ scalar-minimal, and put
$S_0=\rec_{2,E}(\pi_{2,0}\otimes(\alpha_E\circ\det_E))$.
Thus $V=\Ind_{W_E}^{W_F}(\mu S_0)$. Orient the test as
$\Ind_{W_E}^{W_F}(\mu^{-1}\zeta')$ with $\Sw_E\zeta'<m$.
Mackey's formula gives the two factors
\[
 \gamma_E(s,S_0\zeta',\psi_E)\,
 \gamma_E(s,S_0(\mu/\mu^\sigma)(\zeta')^\sigma,\psi_E).
\]
Only the first can drop. We give the common computation of this
drop, since taking unsigned factors would leave a choice in
\eqref{eq:short-odd-ind}.

Write $L/E$ for the inner quadratic field, $R$ for its minimum
depth over $E$, and $\Xi$ for the compact field character on $L$.
Write $\Lambda=\mu^{-1}\zeta$ for the inducing test character
if $E/F$ is unramified and for the compact test character if it
is ramified. In the latter case its inducing character is
$\Lambda\xi$. Put $h=\Sw_E\zeta$ and
\[
\begin{gathered}
 e=e(E/F),\quad w=e-1,\quad k_0=(m+w)/e,\qquad
 t=\max(R,h),\quad D=m-t,\\
 z=\varpi^{\lfloor(D+2w)/e\rfloor},\quad
 \gamma=D+2w-ev_F(z),\qquad i=\lfloor\gamma\rfloor .
\end{gathered}
\]
Let $a$ be the outer coefficient, $\beta$ the inner coefficient
and $C_\zeta$ the coefficient of the perturbation, taking zero
for a tame perturbation. We use
$M=\varpi^{k_0}(a+\beta)$, $A=\varpi^{k_0}(a-C_\zeta)$ and
$\phi=\psi_F(\varpi^{-k_0}\cdot)$. For the characteristic
polynomials $f(X)=\Nm_{L/F}(X-M)$ and $g_A(X)=\Nm_{E/F}(X-A)$
put $Y=g_A(M)/z$ and $B=f(A)/z^2$. At $t>0$ the common central
factor for $\phi$ is
\begin{equation}\label{eq:short-match}
\begin{aligned}
 &\Xi(zY)^{-1}\Lambda(z^2B)^{-1}
 \phi(2\Tr_{L/F}M-4\Tr_{E/F}A)\\[-2pt]
 &\hspace{25mm}\cdot
 \begin{cases}
 (-1)^{2t},&e=1,\\
 \eta(-1),&e=2,\ t\in2\Z,\\
 1,&e=2,\ t\notin2\Z .
 \end{cases}
\end{aligned}
\end{equation}
Here and below $v_E$ is extended to $L$ without renormalizing.
The two differences have valuations $w+D$ and $w$. At equality
of the two lower heights the inner regular residue prevents
further cancellation. Thus $v_E(Y)=\gamma$ and $v_E(B)=2\gamma$.
In the compact integral the two elementary divisors at
nonintegral $t$ have exponents $i,i+1$. For odd $m$ the adjacent
lattices give $q_E^{-1/2}$ in this case, exactly cancelling
$q_E^{\gamma-i}$ from the support and determinant. At even $m$
the volumes $q,q^{-1}$ at integral and nonintegral height cancel
the projected average and determinant, respectively. The two
opposite quadratic sums leave $\chi_{k_E}(-1)$ at positive even
integral height and $1$ at odd height, with $\chi_{k_E}$ the
quadratic character. The unramified test contributes
$(-1)^{v_E(B)}$ at half-integral height. The underlying projection
and lattice evaluations are in Lemma~\ref{calcs:B2.11}--\ref{calcs:B2.17}, \ref{calcs:B2.20}--\ref{calcs:B2.24}.
Undoing the change of additive character gives pair Swan conductor
$8k_0-4(D+2w)/e=4(m+t)/e$.

On the arithmetic side put $B_1=\Nm_{L/E}(M-A)$ and
$B_2=\Nm_{L/E}(M-A^\sigma)$. The two products of arguments
are $zY$ and $B_1B_2^\sigma=z^2B$. If $e=2$, $v_E(B_2)=2$,
so $B_2^\sigma/B_2$ is principal and the two tame corrections
cancel. For $e=1$ the unramified correction contributes
$(-1)^{2D}=(-1)^{2t}$. For ramified $L/E$ the two diagonal
digits at even integral height give $\chi_{k_E}(-1)$, and
the ordinary shells at other heights give one. For unramified
$L/E$ one multiplies $(-1)^{m-t}$ by $-\chi_{k_E}(-1)$ for
each even height among $m,t$. At $t=R$ the residual character
of the low coefficient cancels the inner correction. Since even
$m$ implies $e=1$ and then $\chi_{k_E}(-1)=1$, these products
give exactly \eqref{eq:short-match}. At $t=0$ the first factor
is the finite cuspidal sum over $k_E$, with the outside projection
if $m$ is even. Its comparison uses the finite rank-two Gauss
sum in Proposition~\ref{calcs:B2.14} and Lemma~\ref{calcs:B2.16}.
\end{proof}

\subsection{Whole shells and scalar tests}\label{loc:whole-shell}

\begin{lemma}[Translation of a complete Tate shell]
Let \(\varphi\) have conductor ideal \(\pp_C^c\),
and write \(w\) for the central Tate constant. Suppose
\(\chi(1+x)=\varphi(zx)\) for \(x\in\pp_C^b\), where
\(v_C(z)=c-b-k\) and \(1\le k\le b\). If
\(\zeta(1+y)=\varphi(ay)\) for every \(y\in\pp_C^k\)
and \(v_C(z+a)=v_C(z)\), then
\begin{equation}\label{eq:loc-whole-shell}
 \frac{w(\chi\zeta)}{w(\chi)}
 =\zeta(z+a)^{-1}\chi(1+a/z)^{-1}\varphi(a).
\end{equation}
This preserves the complete quadratic refinement at even
level and applies componentwise to products of fields.
In particular a tame determinant-one representation \(R\)
and a positive-depth character \(\chi\) satisfy
\(w(R\chi)=w(\chi)^{\dim R}\).
\end{lemma}

\begin{proof}
On \(U_C^b\) the two coefficients are \(z\) and \(z+a\),
so both characters have conductor exponent \(b+k\). Averaging
the first Tate integral over \(U_C^b\) imposes
\(v_C(x-z)\ge c-b\) on its variable \(x\), giving \(zU_C^k\).
The second shell is similarly \((z+a)U_C^k\). With variables
\(z(1+y)\) and \((z+a)(1+y)\), the measures and absolute values
agree, and
the extra phase \(\varphi(ay)\) cancels \(\zeta(1+y)^{-1}\).
The same integral remains, nonzero by Tate's functional equation.
This argument retains the entire quadratic refinement of \(\chi\)
when its level is even. On a product of fields apply it on
each component, then induce the differences of dimension zero.

For the last assertion decompose tame inertia into Frobenius orbits. On each unramified
inducing field the tame character contributes its inverse value
at the ordinary coefficient. Comparing with the induced trivial
line gives the permutation determinant there by the unramified
twist law. The product is \(\det R(z)^{-1}=1\). For a
positive-depth quadratic induction restrict \(R\) to its inducing
field and apply this argument there, using induction in dimension
zero once more.
\end{proof}

\begin{proposition}[Scalar factors for totally tame quartics]
Let \(F\) have odd residue characteristic, let \(K/F\)
be totally tame quartic, and let \(m>0\) be odd.
Fix \(\psi_F\) of conductor ideal \(\pp_F\), put
\(\psi_K=\psi_F\circ\Tr_{K/F}\) and \(b=(m+1)/2\).
For \(v_K(\beta)=-m\) and
\(\Xi(1+x)=\psi_K(\beta x)\) on \(x\in\pp_K^b\),
let \(\Pi\) be the compact induction defined below. Write
\(\delta=\det\Ind_{W_K}^{W_F}1\) and
\(\lambda=\lambda_{K/F}(\psi_F)\). There is a unique tame
character \(\nu\) with
\begin{equation}\label{eq:calculation-1}
 \nu|_{F^\times}=\delta,\qquad \nu(\beta)=\lambda.
\end{equation}
For \(V=\Ind_{W_K}^{W_F}(\Xi\nu)\) we have
\(\omega_\Pi=\det V\) and, for every character \(\chi\),
every \(s\) and every nontrivial additive character \(\psi\),
\[
 \eps(s,\Pi\otimes(\chi\circ\det),\psi)
 =\eps(s,V\otimes\chi,\psi).
\]
The standard and dual Euler factors are one. The common
conductor is \(4+\max(m,4\Sw_F\chi)\).
\end{proposition}

\begin{proof}
\proofstep{1}{The compact type}\hypertarget{proofstep:236229}{}
Let \(\mathfrak A\) preserve the fractional-ideal chain of \(K\), put \(\frP=\operatorname{rad}\mathfrak A,\ U^j=1+\frP^j\), and define

\begin{equation*}
\fitmath{.982\linewidth}{J=K^\times U^b,\quad \Lambda|_{K^\times}=\Xi,\quad
 \Lambda(1+Y)=\psi_F(\tr(\beta Y)),\quad
 \Pi=\mathrm{c\!-\!Ind}_J^{\GL_4(F)}\Lambda.}
\end{equation*}

The local minimal-type construction makes \(\Pi\) supercuspidal.

\proofstep{2}{Correction character and local type}\hypertarget{proofstep:237876}{} 

Choose a uniformizer \(\rho\) of \(K\) with \(\rho^4=t_0\in F\), using bijectivity of fourth powers on principal units. The discriminant square class of \(X^4-t_0\) is \(-t_0\), so \(\delta(t_0)=(-t_0,t_0)_F=1\). Duality gives \(\lambda^2=\delta(-1)\), hence \(\lambda^4=1\). The quotient \(K^\times/(F^\times U_K^1)\) is cyclic of order four generated by \(\beta\). Its fourth power has ground representative \(t_0^{-m}\) times a fourth power of a ground unit, on which \(\delta\) is trivial. This proves existence and uniqueness in \eqref{eq:calculation-1}, and invariance under changing \(\beta\) in its ordinary coset.

The different exponent is three, so \(\psi_K\) has conductor ideal \(\pp_K\). The prescriptions for \(\Lambda\) agree and are multiplicative since \(2b-m=1\). This is a one-dimensional type; there is no Heisenberg extension to normalize. After adjoining fourth roots of unity by an unramified extension, the conjugate top coefficients differ by distinct fourth roots raised to the odd power \(-m\). Thus their wild characters are distinct and \(V\) is irreducible without a Galois hypothesis. Finally

\[
 \det V=\delta(\Xi\nu)|_{F^\times}=\Xi|_{F^\times},
\]
and \(V_0=\Ind_{W_K}^{W_F}\nu\) is tame with determinant one.

\proofstep{3}{Matrix functional equation}\hypertarget{proofstep:239232}{} 

Write \(w(R)=\varepsilon(1/2,R,\psi_F)\). It suffices initially to take unitary \(\chi\). For \(h>0\), choose an ordinary coefficient \(c\) with \(v_F(c)=-h\); for tame \(\chi\), set \(c=0\). Put

\begin{equation*}
\fitmath{.982\linewidth}{S=\max(m,4h),\quad N=\lfloor S/2\rfloor+1,\quad z=\beta+c.}
\end{equation*}

The valuations differ and \(v_K(z)=-S\). On \(U^N\), the twisted type is \(Y\mapsto\psi_F(\tr(zY))\): the \(r\)-th determinant coefficient of \(Y\in\frP^N\) has valuation at least \(\lceil rN/4\rceil\), and \(2N>4h\) eliminates the higher determinant terms against \(\chi\).

We use \(f=\Lambda\) on \(J\), zero elsewhere, a coefficient of the compact induction, and twist it first, \(f_\chi(g)=f(g)\chi(\det g)\). Take

\begin{equation*}
\fitmath{.982\linewidth}{\Phi(1+Y)=\psi_F(-\tr(zY))
 \quad(Y\in\frP^N),\qquad \Phi=0\text{ elsewhere}.}
\end{equation*}

For trace-self-dual measure,

\begin{equation*}
\fitmath{.982\linewidth}{(\frP^N)^\perp=\frP^{1-N},\qquad
 \vol(\frP^j)=q^{2-4j}.}
\end{equation*}

The Fourier transform is \(\vol(\frP^N)\psi_F(\tr Y)\) on \(z+\frP^{1-N}=zU^{S+1-N}\). Dividing the dual Godement--Jacquet integral by the original gives

\begin{equation}\label{eq:calculation-3}
\fitmath{.862\linewidth}{\eps(s,\Pi\chi,\psi_F)
 =q^{2-4N}q^{S(5/2-s)}
 \sum_{u\in U^{S+1-N}/U^N}
 \Lambda((zu)^{-1})\chi(\det(zu))^{-1}
 \psi_F(\tr(zu)).}
\end{equation}

Ordinary-character cancellation makes the summand independent of representatives.

\proofstep{4}{Smaller twists}\hypertarget{proofstep:240894}{} 

For \(4h<m\), \(S=m\) is odd, \(N=b\), and the quotient has one element. The prefactor is \(q^{m(1/2-s)}\), because \(2b=m+1\). Thus

\begin{equation*}
\fitmath{.862\linewidth}{\eps(s,\Pi\chi,\psi_F)
 =\Xi(z)^{-1}\chi(N_{K/F}z)^{-1}\psi_K(z)
 q^{m(1/2-s)}.}
\end{equation*}

The Tate formula for \(\Xi\nu\chi_K\) has the same stationary term and the extra factor \(\nu(z)^{-1}\). Since \(z/\beta\in U_K^1\), this is \(\lambda^{-1}\). Local epsilon induction multiplies by \(\lambda\), proving the equality, including tame twists.

\proofstep{5}{Larger twists and both residual parities}\hypertarget{proofstep:241461}{} 

For \(4h>m\), \(N=2h+1\) and the residual quotient is \(\frP^{2h}/\frP^{2h+1}\simeq k^4\). It is ordinary for the type since \(2h\ge b\). Its phase cancels the \(\beta\)-part of the Fourier phase, leaving

\begin{equation}\label{eq:calculation-5}
\fitmath{.862\linewidth}{R_h=q^{-2}\sum_{X\in\frP^{2h}/\frP^{2h+1}}
 \chi(\det(1+X))^{-1}\psi_F(c\tr X).}
\end{equation}

For \(h=2a\), representatives are \(\varpi_F^a\diag(x_1,x_2,x_3,x_4)\). Their determinant is the exact product of the diagonal factors, so this is the fourth power of the normalized rank-one middle sum. For \(h=2a+1\), entries shift the four cyclic positions by two and form two disjoint two-cycles. The trace is zero. To the required precision the determinant is the product of two factors \(1-\varpi_F^h x_i x_{i+2}\), up to nonzero unit coefficients from the chain basis. The character is linear on them. Each normalized hyperbolic sum is one, since \(\sum_{x,y\in k}\Psi(a xy)=q\) for \(a\ne0\). Thus \(R_h=1\), the fourth power of the one-term rank-one sum for odd \(h\).

Putting \(R=1+\beta/c\in U_K^1\), this gives

\begin{equation}\label{eq:calculation-6}
\fitmath{.862\linewidth}{\frac{w(\Pi\chi)}{w(\chi)^4}
 =\omega_\Pi(c)^{-1}\Xi(R)^{-1}
 \chi(N_{K/F}R)^{-1}\psi_K(\beta).}
\end{equation}

The centred volume is \(q^{2-4(2h+1)}q^{8h}=q^{-2}\), verifying \eqref{eq:calculation-5}.

On the Weil side compare Tate sums for \(\Xi\nu\chi_K\) and \(\nu\chi_K\), with initial group \(U_K^{2h+1}\) and middle group \(U_K^{2h}\). The ordinary \(\Xi\)-phase cancels the \(\beta\)-part; their quotient is \eqref{eq:calculation-6}, since \(\nu(R)=1\). For the tame determinant-one \(V_0\), the local tame twisting identity gives

\begin{equation*}
\fitmath{.982\linewidth}{\eps(s,V_0\chi,\psi_F)=\eps(s,\chi,\psi_F)^4.}
\end{equation*}

By the tame determinant calculation above, the correction is the determinant at \(c\), hence one. Only \(h>0\) is needed. This proves the higher-twist identity. Explicit powers in \eqref{eq:calculation-3} and the Tate formula give the conductor. Central characters give additive-character scaling. Unramified complex-power twists give all quasi-characters and all \(s\).
\end{proof}

\begin{proposition}[Quartics of ramification and residue degrees two]
Let \(K_0/F\) be unramified quadratic and \(K/K_0\)
ramified quadratic. For odd \(m\), a regular coefficient
\(v_K\beta=-m\) with
\(u=\overline{\varpi_F^m\beta^2}\in k_2\setminus k\)
has the unique tame correction
\[
 \nu|_{K_0^\times}=\omega_{K/K_0},\qquad
 \nu(\beta)=\lambda_{K/K_0}(\psi_{K_0}).
\]
The corrected induction matches all scalar factors of the
compact type. At an equal-depth quadratic test with leading
square \(w\in k^\times\), the required residue correction
is \(\chi_{k_2}(1-w/u)=
\chi_k(N_{k_2/k}(1-w/u))\), giving the signed correction
in the pair chart.
\end{proposition}

\begin{proof}
\proofstep{1}{Quartics of ramification and residue degrees two}\hypertarget{proofstep:244458}{} 
Take \(K_0/F\) unramified quadratic and \(K/K_0\) ramified quadratic, with \(m\) odd, \(v_K\beta=-m\), and

\begin{equation*}
\fitmath{.982\linewidth}{u=\overline{\varpi_F^m\beta^2}\in k_2\setminus k.}
\end{equation*}

Its parameter-side correction is

\begin{equation*}
\fitmath{.862\linewidth}{\nu|_{K_0^\times}=\omega_{K/K_0},\quad
 \nu|_{U_K^1}=1,\quad
 \nu(\beta)=\lambda_{K/K_0}(\psi_{K_0}).}
\end{equation*}

This is a valid local definition: the quotient by \(K_0^\times U_K^1\) has order two generated by \(\beta\), and \(\beta^2=-N_{K/K_0}\beta\) modulo principal units, so the required square relation is epsilon duality. The residue character of \(\nu\) is the quadratic character of \(k_2^\times\); it is generally nontrivial. Induction in stages gives determinant one for \(\Ind_{K/F}\nu\), and

\begin{equation*}
\fitmath{.982\linewidth}{\lambda_{K/F}(\psi_F)=\lambda_{K/K_0}(\psi_{K_0}),}
\end{equation*}

since the unramified quadratic constant occurs to exponent two. The scalar proof above adapts with period two and residue degree two, using \(U^{h+1},U^h\) for higher scalar twists. Here \(\vol(\frP^j)=q^{4-8j}\), and the high-twist residual space has dimension eight over \(k\), with normalized prefactor \(q^{-4}\). For even \(h=2a\), representatives are block diagonal with blocks \(\varpi_F^a A,\varpi_F^a B\), \(A,B\in M_2(k)\). In each block, the exact determinant factors into its two diagonal terms and one off-diagonal product at grade \(h\). The latter is a hyperbolic pair and contributes \(q\). The two blocks therefore give four rank-one middle sums with their required normalization. For odd \(h=2a+1\), representatives are off-diagonal blocks \(\varpi_F^{a+1}A,\varpi_F^aB\); their determinant is \(1-\varpi_F^h\tr(AB)\) to the needed precision. The trace pairing on \(M_2(k)\) is perfect, so its sum is \(q^4\), canceling \(q^{-4}\). The ordinary phase again cancels and the determinant-one tame reference gives the fourth power.

At equal-depth quadratic tests the normalized squared test coefficient is \(w\in k^\times\), whereas \(u\notin k\). Thus the leading frequencies cannot cancel. The extra residue factor is essential:

\begin{equation*}
\fitmath{.862\linewidth}{\nu\bigl(g(\beta)/\beta^2\bigr)
 =\chi_{k_2}(1-w/u)
 =\chi_k\bigl(N_{k_2/k}(1-w/u)\bigr).}
\end{equation*}
This norm is the residue of \(f(X)/f(0)\) in the pair chart
below. Together with the test character at \(f(0)\) it gives
the full signed correction. For comparison, in the unramified
degree-four row at positive even level the parity normalization is
\begin{equation*}
\fitmath{.982\linewidth}{\xi(a)=(-1)^{v(a)}\Xi(a)\,
 \chi_k\big(N_{k_4/k}\overline{a\varpi^{-v(a)}}\big).}
\end{equation*}
The middle sum below retains precisely this residue character.
\end{proof}

\subsection{The finite factors and their lifts}\label{app:A3}

The common finite-field comparison is used for source ranks three and four. In passing to local factors the sign includes both the Frobenius contribution and the sign in the Whittaker functional equation.

\begin{lemma}[Cancellation on the last ramification quotient]\label{calcs:A3.1-84043-0}\label{calc:255xy}
Let the irreducible Weil representations \(V_i\) have ranks \(n_i\) that are powers of the residue characteristic, a common positive slope \(d\), and scalar action on \(I^d\). Let \(D_i\) be their tame-variation coefficients as in \eqref{calc:246a}, and put \(N=\max_i n_i\). Then
the inequality \(\Sw(\bigotimes_i V_i)<d\prod_i n_i\) holds if
and only if
\[
 \sum_i\operatorname{in}(D_i^{N/n_i})=0
 \quad\text{in }\pp_F^{-Nd}/\pp_F^{1-Nd}.
\]
The coefficients are those of the factors, including any duals.
\end{lemma}
\begin{proof}
Use the inverse tame variation convention
\(w(V_i\mu)/w(V_i)=\mu(D_i)^{-1}\) for an additive character
of conductor ideal \(\pp_F\). Only this convention from
\eqref{calc:246a} is used. Existence follows from
\cite[Theorem~4.6]{DeligneHenniart} on tame twists and
\(v_F(D_i)=-n_i d\) from unramified variation. The scalar
hypothesis holds for wild-irreducible inputs since the last
ramification group centralizes wild inertia.
The same criterion detects disappearance of the top slope if one
tensors further with nonzero factors of strictly lower slope.

Indeed choose a finite tame \(K/F\) so that the image of \(W_K\) in the product of the projective images is precisely the joint wild image. Take the preimage of that subgroup in the finite joint quotient. Finiteness follows since a Frobenius power centralizes each finite inertia image and hence acts by scalars. The common projective kernel gives a totally ramified Galois \(p\)-extension \(D/K\) of degree \(b\), possibly one, with last break strictly below \(e(K/F)d\) because all terminal actions are scalar. Thus each \(V_i|_{W_D}\) is \(n_i\) copies of one character, and the general argument of Lemma~\ref{lem:tame-tensor-drop}
applies. Its proof uses only induction, tame variation and
the different formula. Indeed the permutation representation
of \(D/K\) has all breaks strictly below \(e(K/F)d\),
so its rank-zero part and a tame difference have sum of breaks
strictly below that slope. The two-perturbation identity
\cite[Theorem~4.9]{DeligneHenniart} thus raises the tame
variation over \(K\) to the \(b\)-th power. Every tame
character upstairs comes from \(K\) by norm since this power
bijects residue units and the residue degree is one. For trace additive characters the Tate coefficients satisfy \(c_i^{n_i}\equiv D_i\bmod U_D^1\) multiplicatively, including valuation. All \(c_i\) lie on the same grade. Herbrand identifies the last groups, and the last characters multiply by addition of their coefficients on that grade. Raising to the \(N\)-th power is additive and injective between the associated grades, and extension of the ground grade into \(D\) is injective. This proves the criterion.

In particular for ranks \(4,2\) in residue characteristic two, the criterion of Lemma~\ref{calcs:E1.6} holds for every odd \(m\ge1\) with the same proof. Given a wild-irreducible quartic of Swan \(2m\), the detecting quadratic leading digit is the unique square root of \(\overline{\varpi^{2m}D_Y}\). All residue digits occur by the rank-two ordinary types (a quadratic Eisenstein generator of prescribed leading norm, rescaled to odd level \(m\), and any extension of the ordinary character). For \(m=1\) this selects the test without a quadratic field of break below \(1/2\). This is a test for a strict drop, not a formula for the exact minimum after the drop.
\end{proof}

\begin{lemma}[Tame twists of Swan-one quadratic tensors]\label{calcs:A3.1-84006-0}\label{calc:255xw}
In characteristic two, the Swan-one quadratic parameters have the tame-twist factors obtained from their ordinary coefficients and the rank-one Gauss sums. For two distinct parameters \(\mathcal K_u,\mathcal K_v\), the tame variation is \(\mu((u+v)^2/T^2)^{-1}\). For the tensor square, at a nontrivial residue character \(\eta=\mu|_{k^\times}\), its centred factor is
\[
\mu(T/u)q^{-1/2}G(\eta^{-2},\Psi),\qquad
G(\lambda,\Psi)=\sum_{x\in k^\times}\lambda(x)\Psi(x).
\]
Here the parameters and additive character have the characteristic-two normalization used above; the untwisted central phases are the previously established ones.
\end{lemma}
\begin{proof}
\proofstep{1}{Scalar extension in mixed characteristic}\hypertarget{proofstep:252097}{}  For mixed characteristic take Lemma~\ref{calcs:A3.1-84043-0} first, then Lemma~\ref{calc:255xx} for the exact small conductors if needed. The characteristic-two normalization used below has no role in either proof. To justify the scalar extension in Lemma~\ref{calcs:A3.1-84043-0}, write \(R\) for the last positive break of the joint projective quotient over \(K\), or zero if trivial. For \(x=e(K/F)d>R\) its Herbrand function has inverse of slope \(b\) near \(x\). Hence \(I_D^{\psi_{D/K}(x)}=I_K^x\) and the same holds immediately above. Reciprocity on the abelian quotient then identifies cancellation on that group with cancellation on the whole last unit quotient. The coefficient comparison needs only tame characters of \(D\). A prescribed residue character pulls back from \(K\) by inverse \(b\)-th powering, and one sets the value on the norm of a uniformizer freely since its \(K\)-valuation is one. Thus this step requires neither a cyclic projective image nor an odd-degree descent of a root number. In Lemma~\ref{calcs:A3.1} the simultaneous wild quotient over \(K\) is elementary abelian and totally ramified. Every nonzero linear functional has break exactly one, so its full image occurs on \(I_F^{1/3}\). This verifies the group on which the disjoint-plane argument is made. The additive cancellation and the bound \(8/3\) for the triple use no uncalibrated sign. The final Gauss identity below uses \(G(\eta^{-a},\Psi)=\eta(\alpha)^aG(\eta^{-a},\Psi_0)\) for \(a=1,2\), with the two latter Gauss sums equal by squaring. The absolute values at the trivial twist remain separate inputs.

Use \(F=k((T))\) and the pure type and parameter of
Definition~\ref{def:quadratic-swan-one-type}. Its determinant
is one by the trivial field label and central compatibility
in rank two. Thus the parameter is symplectic. The tensor of
two such parameters is orthogonal of determinant one, so its
untwisted phase is one by Lemma~\ref{lem:loc-orthogonal}.
For the Swan conductors use Lemma~\ref{calcs:A3.1}, whose
ramification argument requires no tensor phase.

For \(u\ne v\), the terminal action of \(\mathcal K_u\otimes\mathcal K_v\) is scalar since it is scalar on each factor. The tensor is wild-irreducible by Lemma~\ref{calcs:A3.1},
so Corollary~\ref{cor:one-drop} applies. The test is \(\mathcal K_{u+v}\), by the triple Swan \(3<4\). The quadratic coefficient has determinant \((u+v)/T\), so the tame ratio is \(\mu((u+v)^2/T^2)^{-1}\). The same proof applies to the rank-four tensor induction with conjugate roots, using its terminal restriction and the same ground test. No descent of epsilon factors is needed.

For equal labels put \(A=\Ad^0\mathcal K_u\). The tensor square is \(1\oplus A\), with \(A^{P_F}=0\) by wild irreducibility and \(\Sw A=1\). Write \(\Psi=\Psi_0(\alpha\,\cdot)\) with \(\Psi_0\) the absolute trace sign, and \(U=T/(\alpha^2u)\). The pure quadratic type then has coefficient \(1/\sqrt U\) for the logarithmic character \(\psi_0\) of \(\Psi_0\), with trivial field label. Equivalently \(b=\alpha u b'\) gives the canonical phase \(1/b'+b'/U\). The field automorphism squaring residue coefficients and fixing
\(U\) preserves the type in these coordinates and preserves
\(\psi_0\) by invariance of the absolute trace. It therefore
preserves the parameter by uniqueness in rank two, since the
standard character-twist identities transport under this
change of field coordinates. Thus the tame variation character of \(A\) for \(\psi_0\) is fixed by squaring on characters trivial on \(U\), so is trivial there. Multiplicativity follows from \cite[4.9]{DeligneHenniart} as in Corollary~\ref{cor:one-drop}, applied to each wild constituent. Its unramified exponent is one. Scaling to \(\psi_F\) gives
\begin{equation*}
\fitmath{.987\linewidth}{D_A(\mu)=\mu(\alpha)^3\mu(U)=\mu(T)\eta(\alpha/u),\qquad \eta=\mu|_{k^\times}.}
\end{equation*}
The untwisted central phase of \(A\) is one by the tensor-square phase and that of the trivial line. For \(\eta\ne1\) the scalar line contributes the Tate factor \(q^{-1/2}G(\eta^{-1},\Psi)\) at the centre. Since \(G(\eta^{-2},\Psi)=\eta(\alpha)G(\eta^{-1},\Psi)\) by Frobenius substitution at \(\Psi_0\), the answer is \(\mu(T/u)q^{-1/2}G(\eta^{-2},\Psi)\). For \(\eta=1\) the logarithmic exponents \(1,-1\) cancel. The calculation works for every residue field and additive normalization. The conductor input follows locally from Lemma~\ref{calcs:A3.1} below.
\end{proof}

\begin{lemma}[Swan conductors of quadratic tensor products]\label{calcs:A3.1}\label{calc:255xx}
Let \(V_i\) be irreducible quadratic Weil representations of Swan conductor one over a field of residue characteristic two. Define their nonzero residue digits \(a_{V_i}\) by
\[
D_{V_i}(\nu)=\nu(a_{V_i}/\varpi)^{-1}
\qquad(\nu\text{ tame}).
\]
The last characters of their tensor product cancel exactly when \(\sum_i a_{V_i}=0\). Two distinct digits give a wild-irreducible tensor of Swan conductor two. A triple has Swan conductor four if the sum of its digits is nonzero, and Swan conductor three if that sum is zero.
\end{lemma}
\begin{proof}
Let \(F\) have residue characteristic two, uniformizer \(\varpi\), and \(\psi\) of conductor ideal \(\pp_F\). For any irreducible quadratic Weil representation \(V\) of Swan one define \(a_V\in k^\times\) by
\(D_V(\nu)=\nu(a_V/\varpi)^{-1}\qquad (\nu\ \mathrm{tame}).\)
We use any unit lift. This exists uniquely by the tame variation in the proof of Lemma~\ref{lem:tame-tensor-drop} and the unramified exponent one. No rank-four comparison or Fourier theorem is needed. For any finite list of such representations the following describes the last character of their tensor product.

\proofstep{1}{Projective inertia}\hypertarget{proofstep:257587}{}  The wild action is irreducible by the last paragraph of the proof of Lemma~\ref{lem:tame-tensor-drop}. Its projective image is a nontrivial finite two-group. If the centre has a unique involution, inertia permutes its two eigenlines, necessarily transitively. This gives a quadratic inertia character of positive break at most \(1/2\), impossible. A finite character of inertia extends to the Weil group after a finite unramified extension by fixing it under a Frobenius power, so its positive break is integral. If there are two distinct central involutions, their common centralizer in \(\mathrm{PGL}_2(\mathbf C)\) is their Klein four group (in coordinates use \(z\mapsto-z,\ z\mapsto1/z\)). Thus the wild image is Klein four. Tame inertia cyclically permutes its three nonidentity elements, since a fixed involution is again impossible. Its effective order is three by the same centralizer computation. The projective inertia has one positive lower jump \(j\), because every ramification subgroup is normal. Its upper jump is \(j/3\le1/2\), hence exactly \(1/3\). In particular \(\Sw(V\otimes V^\vee)=1\), by the three nontrivial characters on the traceless part.

\proofstep{2}{Common scalar restriction}\hypertarget{proofstep:258763}{}  Take a tame extension \(K/F\) of ramification degree three, enlarging the residue degree so the simultaneous projective image of \(W_K\) equals that of wild inertia. Indeed each projective Weil image is finite, since a Frobenius power centralizes the finite linear inertia image and is therefore scalar, and one may take a common power of a Frobenius lift acting trivially in these finite images. The simultaneous projective kernel cuts out \(D/K\), totally ramified elementary abelian of degree \(b\), with only break one. After the tame extension all characters of the joint image have break at most one, and each nonzero character has positive integral break by total ramification. Thus \(I_F^{1/3}\) surjects onto the joint image. On \(W_D\) each \(V\) is two copies of a line \(\chi_V\) of break \(H=1+b/2\), by Herbrand.

We use trace additive characters. For every tame \(\lambda\) of \(K\) the induction formula gives \(D_{V_K}(\lambda)=D_V(\lambda|_{F^\times})\). Indeed \(\Ind\lambda-\Ind1\) is tame of rank zero with determinant \(\lambda|_{F^\times}\) by transfer, so \cite[4.6]{DeligneHenniart} applies. Every tame \(\mu\) on \(D\) equals \(\lambda\circ N_{D/K}\) since the residue norm is the \(b\)-th power and the residue degree is one. The permutation representation of \(D/K\) has breaks at most \(1<3/2\). Applying the two-perturbation calculation in the proof of Lemma~\ref{lem:tame-tensor-drop} to \(V_K\) and this permutation gives
\begin{equation*}
\fitmath{.987\linewidth}{D_{V_D}(\mu)=D_{V_K}(\lambda)^b
              =\mu(a_V/\varpi)^{-1}.}
\end{equation*}
Let \(c_V\) be a top coefficient of \(\chi_V\) for \(\psi_D\). The Tate formula gives \(D_{V_D}(\mu)=\mu(c_V)^{-2}\), so \(c_V^2\equiv a_V/\varpi\bmod U_D^1\) multiplicatively. In particular every \(c_V\) has order \(-3b/2\), also obtained from the conductor ideal exponent \(2-b\) and \(H=1+b/2\). The squaring map on this one graded line is additive and injective. Therefore the last characters in a tensor product cancel exactly when the sum of their \(a_V\)'s is zero in \(k\). This tests the entire last group, since \(I_D^H=I_F^{1/2}\). Duality leaves that digit unchanged.

\proofstep{3}{Distinct inertia digits and tensor slopes}\hypertarget{proofstep:260960}{}  Distinct digits give a tensor of pure slope \(1/2\), irreducible already on \(I_F^{1/3}\). Indeed the two projective character planes in the dual of \(\Gal(D/K)\) are simple under tame conjugation, so they coincide or are disjoint. If equal, the commutator signs of the two lifts are identical, since there is a unique nonzero alternating form on a two-dimensional binary space and the lifts of distinct projective involutions anticommute. The tensor on \(W_K\) would split into lines of break \(3/2\), impossible. For disjoint planes the image on \(I_F^{1/3}\) is the direct product of two Klein four groups. The lifts generate the full matrix algebra on each factor, hence on the tensor. Three digits with nonzero sum give Swan four. If their sum vanishes they are pairwise distinct, and the tensor of the first two is irreducible of rank four on \(I_F^{1/3}\), so has no intertwiner with the third. The triple Swan is an integer at least \(8/3\) and strictly less than four, hence three.

In characteristic two \(a_{\mathcal K_u}=u\) by the ordinary rank-two functional equation. This supplies the conductor input used above for tame twists. In mixed characteristic it works directly with the same ordinary digit. The result determines the conductors and tame quotients, without determining absolute epsilon phases by itself.
\end{proof}

\begin{lemma}[A phase determined by its Frobenius powers]
\label{lem:unit-power-sums}
Let \(b_d\) be a finite exponential sum as in Lemma~\ref{lem:power-sums},
with \(|b_d|=1\) for \(d\ge1\). Then
\[
 b_1=b_2^2/b_3,\qquad b_1^2=b_2^3/b_4 .
\]
Thus degrees two and three determine the phase, while degrees
two and four determine its square.
\end{lemma}
\begin{proof}
Substitute \(b_d=\epsilon z^d\), \(\epsilon=\pm1\), from
Lemma~\ref{lem:power-sums}.
\end{proof}

\begin{lemma}[Depth-zero Whittaker reduction]\label{lem:loc-finite}
Let \(n>l\), \(a=n-l-1\), and let \(\pi_n,\pi_l\) be the
depth-zero lifts of finite cuspidals \(\rho_n,\rho_l\).
We use opposite Whittaker characters with \(\psi_F\) of conductor
ideal \(\pp_F\), residue character \(\Psi\), and the
Bessel normalization of \cite[Proposition~2.6]{SZ23}. Then
\[
 \omega_{\rho_l}(-1)^{n-1}
 \gamma(s,\pi_n\times\pi_l,\psi_F)
 =q^{la/2}\gamma(\rho_n\times\rho_l,\Psi).
\]
This holds over either field characteristic, for arbitrary
compatible central extensions.
\end{lemma}
\begin{proof}
We give the integral argument of \cite[proof of Theorem~3.1]{Ye19}
with the measures explicit. Write \(U_j,P_j,K_j,K_j^1\) for the
upper unipotent, mirabolic, integral and first congruence groups
of rank \(j\). The finite Whittaker functional on the inducing
representation gives, by compact induction, a function supported
on \(U_j F^\times K_j\) with value
\(\psi(u)\omega_{\pi_j}(z)J_j(\bar k)\) at \(uzk\), with
\(J_j(1)=1\) and the opposite sign in the second rank.
The finite restriction to the mirabolic is induced from its
maximal unipotent by the generic character. Its Bessel function
therefore restricts to that character extended by zero.
Consequently on \(P_j\) the support is \(U_j(K_j^1\cap P_j)\).
In the index-zero integral the surviving set modulo \(U_l\)
is \((U_l\cap K_l^1)\backslash K_l^1\), and its quotient
volume is the integral.

For the dual integral put \(h=w_l{}^tg^{-1}\), with \(w_j\)
the reversing permutation matrix. The first argument in the
original Whittaker function, after duality, is
\[
 \begin{pmatrix}
 0&1&0\\0&0&I_a\\h&0&-h\,{}^tX w_a
 \end{pmatrix},\qquad X\in M_{a,l}(F),
\]
with empty blocks omitted. If this is \(T^j u k\), the fixed
column forces the corresponding column of \(k\) to be
\(T^{-j}e_1\). Primitivity gives \(j=0\), hence \(|\det h|=1\).
The lower \(l\) rows, after an upper unitriangular operation
within these rows, are integral. Their first block is thus in
\(K_l\), and the last gives integral \(X\). Reducing now gives
the finite rectangular sum. The common quotient volume in \(h\)
cancels. The finite functional equation at index \(a\) contributes
\(q^{la}\) times the normalized finite factor, and each of the
\(la\) additive coordinates contributes
\(\vol(\pp_F)=q^{-1/2}\).
The central sign in the local equation gives the asserted formula.
The uniformizer extensions never occur on this shell.
\end{proof}

\begin{proposition}[Finite factors in ranks three and four]\label{calcs:A3.2}\label{calc:255ye}
For ranks \(n=3,4\), the finite generic factor for a pair of Green labels of ranks \(n\) and two equals the product of Gauss sums over their common Frobenius orbits, with the sign and normalization in the formula below. This includes labels descending to proper subfields. For regular labels, the resulting local depth-zero pair factors equal the arithmetic factors.
\end{proposition}
\begin{proof}
\proofstep{1}{The two ranks and their labels}\hypertarget{proofstep:266122}{}
Let \(k=\mathbb F_q\), \(k_j=\mathbb F_{q^j}\), and fix a
nontrivial additive character \(\Psi\) of \(k\). Use the Green
labels of \cite[Proposition~4.9]{SZ23}. A label of orbit length
\(e\) on \(k_r^\times\) descends by norm to a regular label on
\(k_e^\times\). Its generic constituent has \(r/e\) copies of
the corresponding cuspidal in its support.

Let \(n=3,4\), \(g=\gcd(n,2)\), \(h=2n/g\). Take arbitrary characters \(\alpha,\beta\) of \(k_n^\times,k_2^\times\), including labels descending to a proper subfield, and put \(b=\beta(-1)\). Define \(G_j(\lambda)=\sum_{v\in k_j^\times}\lambda(v)\Psi(\Tr_{j/1}v)\). For the generic constituents with these labels, before duality of the second factor, put \(M=q^{-n}\Gamma(\pi_\alpha\times\sigma_\beta,\Psi)\) in the Soudry--Zelingher convention. Then
\begin{equation}\label{eq:calculation-9}
\fitmath{.987\linewidth}{M=B:=(-1)^n b^n q^{-n}\prod_{i=0}^{g-1}
 G_h\big((\alpha^{-1}\circ N_{h/n})(\beta^{q^i}\circ N_{h/2})\big).}
\end{equation}

\proofstep{2}{Generic projection and an integral power sum}\hypertarget{proofstep:272144}{} 

For \(d\ge1\) use the torus \(\mathrm{Res}_{k_r/k}\mathbb G_m\) over \(k_d\) with norm-pulled character, for \(r=n,2\). Its geometric slots are the original \(r\) slots, now permuted by the \(d\)-th power of the original cycle. Let \(M_d\) denote the normalized Shahidi factor for their generic representations at \(q^d,\Psi_d=\Psi\circ\Tr_{k_d/k}\).

The Bessel value of a representation \(\pi\) of \(\GL_r(k_d)\) is \(\tr(\pi(g)e_\Psi)\), where \(e_\Psi\) is the normalized Whittaker idempotent. One can replace \(\pi\) by the virtual character \(\epsilon_G\epsilon_T R_T^G(\theta)\), including a nonregular torus label. Indeed all constituents are in one geometric series. For connected centre that series has just one generic constituent, and its coefficient in the signed Deligne--Lusztig character is \(+1\). The other constituents have zero Whittaker idempotent. These assertions follow from \cite[Corollary~6.3, Theorem~6.8 and (10.7.1), (10.7.3)]{DeligneLusztig}. The claimed cuspidal support follows also by inducing the primitive cuspidals for the same multiset of geometric labels. Parabolic induction of that product stays in the same series by transitivity, and has a unique generic constituent. For each original elliptic \(r\)-torus the sign at the \(d\)-th power is \((-1)^{r-\gcd(r,d)}\). Their product is \(1\) for \(n=4\) and \((-1)^d\) for
\(n=3\). The latter is absorbed by multiplying Frobenius by
\(-1\).

The finite Shahidi Bessel expression (Soudry--Zelingher \cite[Theorem~3.14]{SZ23}) implies that \(M_d\) is a single finite virtual Frobenius power sum, with integral multiplicities. Here are details to ensure compatibility at the degrees where the tori split. In the Deligne--Lusztig character formula \cite[Theorem~4.2]{DeligneLusztig}, sum over \emph{distinct} \(t\in T(k_d)\) conjugate to \(g_{\rm ss}\). The conjugator multiplicity cancels the entire denominator \(|C_G(g_{\rm ss})(k_d)|\), since this centralizer is connected. In \(\GL_r\) the condition is equality of characteristic polynomials of \(t,g\). The summand is \(\theta_d(t)\) times the ordinary Green function in that centralizer evaluated at the unipotent part of \(g\).

This is a trace function on finitely many strata of the incidence of \((g,t)\). Stratify after splitting the torus by the partition of its geometric slots into equal eigenvalues and by the Jordan partition \(\rho\) of \(g\) on each equal-eigenvalue space. These are locally closed rank conditions and descent permutes the strata.

We give an integral construction of the Green weights. On a
block of size \(s\) over the field of cardinality \(Q\), write
\(R_w\) for the Deligne--Lusztig character of the trivial
label for \(w\in S_s\). Its value at a unipotent element of
partition \(\rho\) is the required Green function. We claim
that, as a class function of \(w\), it is a polynomial in
\(Q\) with coefficients in the integral character ring of
\(S_s\).

First, the average of \(R_w\) over \(S_s\) is the trivial
character. Its norm is one by \cite[Theorem~6.8]{DeligneLusztig},
since the inner product counts permutations conjugating the
two indices. Each \(R_w\) contains the trivial character with
coefficient one. Indeed with \(U\) the upper unitriangular
group, take the inverse image of \(U\dot w U\) by the Lang map
\(g\mapsto g^{-1}\Fr(g)\) for the field of size \(Q\).
Its rational group invariants in compact cohomology give
the compact cohomology of \(U\dot w U\), an affine space by
Bruhat decomposition. Passing to the right \(U\)-quotient
removes an affine fibre and hence an even shift and a Tate
factor. Taking the finite torus invariants now gives the
trivial-label calculation of \cite[\S1.9]{DeligneLusztig}:
the torus acts trivially on the top compact line, and the
affine fibre trace is equivariant.

For a partition \(\lambda\) of \(s\), the average over its
Young subgroup \(S_\lambda\) is therefore the permutation
character on rational flags with increments \(\lambda\).
Indeed a full flag in relative position \(w\in S_\lambda\)
with its Frobenius has rational partial flag at these cuts.
Over each such flag one has the product of the corresponding
flag varieties with prescribed relative positions on the
successive quotients. Averaging there gives the trivial
character on each quotient.

The value of this permutation character at the given unipotent
element lies in \(\mathbf Z[Q]\). To see this, choose the
penultimate invariant subspace by Jordan type and continue
inside it. For the nilpotent part \(N\) on the ambient space
\(V\), count injections of a specified module by choosing
images of its cyclic generators in decreasing order of length.
For a length \(l\), the socle image must avoid the span of the
\(i\) preceding socle images, all lying in
\(D_l=N^{l-1}\ker N^l\). Thus the number of choices is
\[
 Q^{\dim\ker N^{l-1}}\big(Q^{\dim D_l}-Q^i\big).
\]
Independence on the socle is equivalent to injectivity.
Impossible types give zero. Divide the product by the same
injection count into the specified module itself to count
subspaces. The divisor is monic, so polynomial division is
integral. The remainder must vanish since its ratio to the
divisor is integral at all prime powers and tends to zero.

Finally these Young averages recover the class function
integrally. For the symmetric group notation see
\cite[Chapter~I, \S7]{Macdonald}. Pair the permutation
character for \(S_\lambda\) with the sign induced from
\(S_{\mu'}\), where \(\mu'\) is the transpose of \(\mu\).
By double cosets the answer counts zero-one matrices with
row sums \(\lambda\) and column sums \(\mu'\), since the
sign must be trivial on the intersection. The first \(j\)
rows have at most \(\sum_{i\le j}\mu_i\) entries equal to
one, and equality for every \(j\) forces every column to be
filled from the top. The matrix of pairings is unitriangular
in dominance order. This proves the claim by expansion in
the induced signs.

Realize each coefficient of \(Q^j\) by a space with even and
odd parts and the indicated difference of characters.
Transport by bijections of the block of slots, attach the
Tate factor \(q^j\), and tensor over the geometric eigenvalues
using the graded permutation rule. On an orbit of length \(b\)
under the \(d\)-th Frobenius, the alternating trace is the
alternating trace of the composite on one block. Indeed a
cycle on odd vectors contributes \((-1)^{b-1}\) and its
total parity contributes \((-1)^b\). Hence the value is the
Green function for the return permutation at \(Q=q^{db}\).
This constructs the required descended virtual Weil sheaf on
the strata. The Kummer Lang sheaf for \(\theta\) supplies
\(\theta_d(t)\).

Insert these two finite character expressions and the unipotent Bessel averages in \cite[Theorem~3.14]{SZ23}. We use the inverse character and opposite additive character for the second Bessel function. Its separate central factor is \(\omega_{\sigma_d}(-1)=\beta(-1)^d\). All denominators are powers of \(q^d\), including replacement of \(U_2\backslash\GL_2\) by the full group divided by \(|U_2|\). They are Tate factors. The matrices and incidence conditions are algebraic, and the unipotent characters come from Artin--Schreier sheaves. Push forward and apply the compactly supported trace formula. This gives \(M_d=\sum_j n_j z_j^d\) with fixed integer \(n_j\).

Let \(N\) count coincident pairs among the \(n\) and \(2\) geometric character slots \emph{with multiplicity}. This geometric number is independent of \(d\). Finite multiplicativity (Soudry--Zelingher \cite[Theorem~3.9 and Corollary~3.12]{SZ23}) and the finite absolute-value theorem \cite[Theorem~4.3]{SZ23} give \(|M_d|=q^{-dN/2}\). Indeed each common orbit of length \(a\) contributes \(a\) for each pair of copies of its cuspidal; unequal cuspidals contribute zero. This argument includes trivial labels and overlapping support.

\proofstep{3}{Finite factors over even extensions}\hypertarget{proofstep:277214}{} 

For every even \(d\), both quadratic slots are degree-one characters over \(k_d\). Multiplicativity and the finite cuspidal-by-character calculation give \(M_d=B(\alpha,\beta)^d\). To check all signs, for a regular degree-\(a\) label \(\vartheta\) and a scalar \(\chi\), the unnormalized Shahidi value is
\begin{equation}\label{eq:calculation-10}
\fitmath{.86\linewidth}{(-1)^{a+1}\chi(-1)^a
 \sum_{x\in k_{da}^\times}\vartheta^{-1}(x)
   \chi(N_{da/d}x)\Psi_d(\Tr_{da/d}x).}
\end{equation}
See \cite[Proposition~4.9 and (4-5)]{SZ23}. Degree one follows directly from the equal-rank Bessel formula \cite[Theorem~3.14]{SZ23} and also holds for a trivial Gauss character.

Let \(c=\gcd(n,d)\), \(\ell=dn/c\). We apply the cuspidal-by-character formula \eqref{eq:calculation-10} to each of the \(c\) source cycles against the two scalar factors. The signs for the source occur twice and the product of the scalar signs is \(b^{dn}=1\). If a cycle label has smaller degree, combine its repeated sums by Hasse--Davenport. The sign again occurs twice. The \(2c\) sums over \(k_\ell\) are lifts from the \(g\) original pair orbits, each repeated \(2c/g\) times, by the diagonal action of Frobenius on the two sets of slots. Each lift has degree \(\ell/h\), and \((2c/g)(\ell/h)=d\). Their product has Hasse--Davenport sign \((-1)^{2c(\ell/h-1)}=1\), including trivial Gauss characters. Thus \(M_d=B^d\). Now apply
Lemma~\ref{lem:unit-power-sums} to \(b_d=q^{dN/2}M_d\).
The values at \(d=2,4\) give \(M^2=M_2^3/M_4=B^2\).

\proofstep{4}{The two signs from the elliptic tori}\hypertarget{proofstep:279284}{} 

Set \(H=k_n^\times\times k_2^\times,\ R=\mathbb Z[1/p,\zeta_p]\), where \(p=\mathrm{char}(k)\). The function \(M(\alpha,\beta)\) on the \emph{entire} dual group is the Fourier evaluation of a single \(m\in R[H]\). In fact the finite Bessel formula uses only sums, integral Green weights, additive \(p\)-th roots of unity and powers of \(q\) in denominators. In the elliptic torus character formula replace each \(\alpha(x)\) by \([x,1]\), each \(\beta(y)\) by \([1,y]\) and inverses by the corresponding inverse group elements. The central factor is represented by \([1,-1]\). Generic projection proved above ensures the same expression works for regular and nonregular labels.

The function \(B\) is the evaluation of a unit of \(R[H]\).
In \(R[k_h^\times]\), put
\[
 \mathcal G=\sum_{x\ne0}\Psi(\Tr_{h/1}x)[x],
 \quad
 \mathcal G^*=\sum_{x\ne0}\overline{\Psi(\Tr_{h/1}x)}[x^{-1}],
 \quad S=\sum_{x\ne0}[x].
\]
Additive orthogonality gives
\(\mathcal G\mathcal G^*=q^h[1]-S\), whence
\(\mathcal G^{-1}=q^{-h}\mathcal G^*([1]+S)\).
For \(0\le i<g\), push \(\mathcal G\) forward under
\(x\mapsto((N_{h/n}x)^{-1},(N_{h/2}x)^{q^i})\).
The remaining multiplier is represented by
\((-1)^nq^{-n}[1,-1]^n\), also a unit.

Let \(u\in R[H]\) represent \(M/B\). Its Fourier values
are signs, so Fourier inversion puts its coefficients in
\(\Z[1/|H|,\zeta_{|H|}]\) as well. Since \(p\nmid|H|\), the
two cyclotomic fields intersect in \(\Q\), and the allowed
denominators are coprime. Thus \(u\in\Z[H]\). Parseval gives
\(\sum_{x\in H}|u_x|^2=1\), so \(u\) is a signed group element.

On \(\beta=1\) the second support consists of two trivial
characters. For \(\alpha\) of orbit length \(a\) descending
from \(\vartheta\), \eqref{eq:calculation-10} and
Hasse--Davenport give
\[
 \Gamma(\pi_\alpha\times1)
 =\bigl((-1)^{a+1}G_a(\vartheta^{-1})\bigr)^{n/a}
 =(-1)^{n+1}G_n(\alpha^{-1}).
\]
Thus \(q^nM=G_n(\alpha^{-1})^2\). On \(\alpha=1\), finite
symmetry \cite[Theorem~3.7]{SZ23} gives
\(\Gamma(1\times\sigma_\beta,\Psi)=
\Gamma(\sigma_\beta^\vee\times1,\Psi^{-1})=-bG_2(\beta)\),
hence \(q^nM=(-bG_2(\beta))^n\). These two expressions are
\(q^nB\) on the respective axes, since the Hasse--Davenport
signs in \eqref{eq:calculation-9} are \((-1)^{2-g}\) and
\((-1)^{n-g}\). The restriction to each axis is therefore one,
which fixes both coordinates and the sign of \(u\).

\proofstep{5}{Local lifting}\hypertarget{proofstep:282567}{}
For regular labels, Lemma~\ref{lem:loc-finite} gives the local Whittaker reduction. In self-dual measures the factor multiplying the finite JPSS value is \(q^{n-3}b^{n-1}\), as recorded in Ye--Zelingher \cite[Theorem~4.3]{YeZe21}. Soudry--Zelingher \cite[Corollary~3.15]{SZ23} multiplies the same finite value by \(q^{2n-3}b\) to obtain \(\Gamma\). The local value with the second factor dualized is consequently \(b^nM\). The arithmetic tensor consists of \(g\) inductions of degree \(h\). Their tame characters are nontrivial by the different orbit lengths, their uniformizer exponents are zero, and the product of the induction signs is \((-1)^{g(h-1)}=(-1)^n\). This gives exactly \(b^nB\). The argument uses neither Ye--Zelingher \cite[Theorem~4.4]{YeZe21} nor any correspondence over a local field of positive characteristic.
\end{proof}

\begin{proposition}[Finite rank-four factors and local lifting]\label{calcs:A3.3}\label{calc:308b}
Over a finite field of odd cardinality, the normalized finite Shahidi factor of generic representations with Green labels of ranks four and two equals the two-orbit Gauss product, including at nonregular labels. For regular labels, the level-zero local factor equals the arithmetic factor after the self-dual measure normalization.
\end{proposition}
\begin{proof}
Set \(n=4\) in Proposition~\ref{calc:255ye}. Now \(g=2\),
\(h=4\), and \((-1)^n b^n=1\), so the product is precisely
\(B(\alpha,\beta)\) of \S\ref{sec:finite-odd}. To record the
local normalization explicitly, take regular labels
\(\alpha=\bar\eta\) and \(\beta=\bar\xi\) of degrees four and
two. By \cite[Corollary~3.15]{SZ23} we have
\begin{equation*}
\fitmath{.987\linewidth}{\Gamma(\pi_\alpha\times\sigma_\beta,\Psi)
       = q^5\beta(-1)\gamma_{\rm fin}(\pi_\alpha\times\sigma_\beta^\vee,\Psi).}
\end{equation*}
Lemma~\ref{lem:loc-finite} with \((n,l)=(4,2)\) gives
\begin{equation*}
\fitmath{.987\linewidth}{\gamma_F(s,\Pi\times\tau^\vee,\psi)
       = q\,\beta(-1)^3\gamma_{\rm fin}(\pi_\alpha\times\sigma_\beta^\vee,\Psi)
       =q^{-4}\Gamma(\pi_\alpha\times\sigma_\beta,\Psi)}
\end{equation*}
for conductor ideal \(\pp_F\). The two central signs cancel. The local integral and the self-dual measure account for all \(s\) in this normalization.

On the Weil side \(A=\Ind_{F_4/F}\eta,\ T=\Ind_{F_2/F}\xi\). Their tensor with the second dual is a sum of two inductions from \(F_4\), of characters with residue labels \(\alpha(\beta^{-q^j}\circ N_{4/2}), j=0,1\). Both are nontrivial, because \(\alpha\) has orbit four. Each centred Tate sum has the positive trace character as in \eqref{eq:calculation-9}, with factor \(q^{-2}\). The unramified quartic induction constant is \(-1\) and occurs twice. The uniformizer values have exponent zero. This is exactly \(B\), and gives the full signed comparison. Both Euler factors are one and the conductor exponent for the ordinary conductor-zero additive normalization is 8. Matching determinant and additive scaling give every \(\psi\), and unramified twists or simultaneous scalar translates follow by standard twist covariance.

For a fixed irreducible quadratic test \(S\) the same comparison
holds at sufficiently high scalar twists \(S\chi\).
Choose the positive unramified character \(\nu\) with
\(\nu^4=|\det A|\). The four characters
\(\nu,\nu,\nu,\nu^{-3}\det A\) have common absolute value and
product \(\det A\), so their normalized induction is irreducible
generic. Apply \cite[\S4, Proposition~4.1]{JS85} to this source
and \(\Pi\) with the quadratic test fixed, transferring the twist
\(\chi\) from the sources to the test. Multiplicativity gives the
four standard quadratic factors. The virtual difference of \(A\)
and the sum of the four characters is tame of dimension zero and
determinant one. Once \(\Sw\chi\) exceeds the break of \(S\),
\(S\chi\) has this single positive break, so the strict half-range
formula in the proof of Lemma~\ref{lem:loc-signed-descent} gives
the same product arithmetically. This use of stability is only
for sufficiently large conductors. For quadratic tests with
character support, apply the scalar comparison \eqref{calc:308a}
to each line. At these twists the tensor has no inertia invariants,
so a monodromy operator contributes no correction.

The gamma-factor identities are
\cite[Theorems~3.7, 3.9, 3.14 and~4.3; Corollaries~3.12 and~3.15;
Proposition~4.9 and equation~(4-5)]{SZ23}.
The local lifting formula is \cite[Theorem~3.1]{Ye19}, with the
self-dual normalization in \cite[Theorem~4.3]{YeZe21}; pair stability
is \cite[Proposition~4.1]{JS85}.
\end{proof}

\begin{proposition}[Depth-zero quartics and quadratic tests]\label{calcs:A3.4}\label{calc:308c}
Let \(F\) have odd residue characteristic, \(A\) be a regular depth-zero irreducible quartic Weil representation, and \(\Pi\) its depth-zero cuspidal representation with matched determinant and standard scalar factors as in \eqref{calc:308a}. Let \(S\) be an irreducible quadratic Weil representation of depth \(t>0\), and \(\sigma\) its matched supercuspidal representation. Write \(\delta=\det A\) and use the local factors of the calculations. Then
\begin{equation*}
\fitmath{.987\linewidth}{\gamma(s,\Pi\times\sigma,\psi)
 =\gamma(s,S,\psi)^3\gamma(s,\delta S,\psi)
 =\gamma(s,A\otimes S,\psi)}
\end{equation*}
in each of the following ranges.

1. The depth satisfies \(t>2\), with arbitrary \(S\).
2. The depth is two, \(S=\Ind_{E/F}\theta\) for the unramified quadratic \(E\), and \(\Sw(\det S)<2\).

The Euler factors on both sides are one, so this also gives the absolute epsilon factor. The hypotheses are preserved by duality, allowing \(S=T^\vee\).
\end{proposition}
\begin{proof}
Twists by an unramified absolute-value character translate \(s\), so the argument can use unitary central characters. The overall additive character may be chosen to have conductor ideal \(\OO_F\), since its scaling in the comparison is governed by the common determinant. The only quadratic pair input is Lemma~\ref{lem:two-dihedral}.
Indeed in odd residue characteristic every irreducible quadratic
parameter is induced from a quadratic extension, and the proof
of that lemma uses only scalar standards and the equal-rank
functional equation.

\proofstep{1}{Common mirabolic vectors of level four}\hypertarget{proofstep:287134}{} 

Let \(B=1\boxplus1\boxplus1\boxplus\delta\), irreducible generic after unitary normalization. Its essential Whittaker vector has level \(c=a(\delta)\in\{0,1\}\). The essential vector of \(\Pi\) has level \(f=4\). In the notation of \cite{JS85}, \(K_m(f)\) consists of integral invertible matrices whose last row off the diagonal lies in \(\pp^f\). The character on this subgroup is the central character evaluated at the lower-right unit. Level zero denotes the full maximal compact with trivial character.

For \(K=\GL_3(\OO_F)\) of volume one, let \(U_j\) integrate right translations by \(\diag(g,1)\) over \(K\diag(\varpi^{-1}I_j,I_{3-j})K\), \(1\le j\le3\), and \(U_0=1\). For each of the \(4-c\) unramified inducing parameters \(\alpha\) of \(B\), with multiplicity, apply the operator
\begin{equation*}
\fitmath{.987\linewidth}{D_\alpha=\sum_{j=0}^3 (-\alpha)^j q^{-j(4-j)/2} U_j.}
\end{equation*}
Each such operation raises the allowed level by at most one. The averaged vector is invariant under upper-left \(K\). For \(g\) in the double coset, \(g^{-1}\) is integral and \(g\in\varpi^{-1}M_3(\OO_F)\). Conjugating an integral upper-right column by \(g^{-1}\) leaves it integral, and conjugating a lower-left row of grade \(m+1\) by \(g\) leaves it of grade \(m\). The lower-right units commute with the translating matrices. The elementary block decomposition of \(K_4(m+1)\) proves the assertion. Thus the output transforms under \(K_4(f)\) by the same character as the quartic essential vector.

Against the opposite normalized spherical Whittaker vector with unramified parameters \(\beta_1,\beta_2,\beta_3\), the adjacent-rank integral for \(U_jW\) acquires the multiplier \(q^{j(4-j)/2}e_j(\beta_1,\beta_2,\beta_3)X^j\), \(X=q^{-s}\). Indeed the determinant substitution supplies \(q^{j/2}X^j\), and the positive elementary spherical Hecke double coset acts on the spherical vector by \(q^{j(3-j)/2}e_j(\beta)\). Thus \(D_\alpha\) multiplies the integral by \(\prod_{b=1}^3(1-\alpha\beta_bX)\). The essential-vector integral for \(B\) is the product of the reciprocal factors for its unramified inducing parameters, while that for the supercuspidal \(\Pi\) is one. The resulting integrals both equal one for every generic unramified triple. See \cite[Corollary~3.3]{Mat13}.

The restrictions of both vectors to upper-left \(\GL_3\) are right \(K\)-invariant. Integral simple-root equivariance bounds their diagonal support by \(\ell_1\ge\ell_2\ge\ell_3\ge0\). On each fixed total grade \(\ell_1+\ell_2+\ell_3\), the opposite spherical Whittaker values are nonzero modulus factors times the independent Schur polynomials \(s_{(\ell_1,\ell_2,\ell_3)}(\beta)\). Hence equality of the integrals at every \(\beta\) proves equality of the restrictions. The Whittaker transformation under the final column gives equality on the whole mirabolic \(P_4\). Both values at the identity are one.

For later use, the argument works at any common level
\(f=a(\Pi)\ge4\) with \(a(\delta)\le f-3\). When
\(c=a(\delta)>0\) there are exactly three unramified
parameters to remove, irrespective of the size of \(c\).
The resulting level is at most \(c+3\), or four if \(c=0\).
The support and Schur polynomial argument is unchanged.

\proofstep{2}{The adjoining character and the rank-two tests}\hypertarget{proofstep:290193}{} 

Take a unitary character \(\lambda\) of conductor \(L\) arbitrarily large compared with \(t,f,a(\det S)\), and put \(\Sigma=\sigma\boxplus\lambda\), an irreducible generic representation of rank three. Its central character has conductor \(L\). Suppose that for every irreducible generic rank-two test \(\tau\) of central character \(\delta\) and conductor at most four one has
\begin{equation}\label{eq:calculation-11}
\fitmath{.86\linewidth}{\gamma(s,\sigma\times\tau,\psi)
 =\gamma(s,S,\psi)\gamma(s,\delta S,\psi),\qquad
 a(\sigma\times\tau)=4(1+t).}
\end{equation}
For all these tests the rank-two standard factors after the scalar \(\lambda\) also agree. The reasons are the known rank-two standard comparison and \cite[4.6]{DeligneHenniart} applied to the rank-zero virtual representation \(T_\tau-1-\delta\) with trivial determinant, where \(T_\tau\) denotes the rank-two Weil--Deligne datum. A Steinberg constituent has tame scalar in odd characteristic here, and after tensoring by the wild character \(\lambda\) the inertia invariants vanish. The exponent of \(\gamma(s,\tau\lambda,\psi)\) is (2L). Thus, by multiplicativity and \eqref{eq:calculation-11},
\begin{equation}\label{eq:calculation-12}
\fitmath{.86\linewidth}{\gamma(s,\Sigma\times\tau,\psi)=Cq^{-2\kappa s},\qquad
 \kappa=L+2(1+t),}
\end{equation}
where \(C\ne0\) is independent of \(\tau\). In particular \(\kappa\) is an integer since \(2t=\Sw S\).

Apply \cite[\S4.4]{JS85} with \(r=4,\chi=1\) and rank-three representation \(\Sigma\), to the two common mirabolic vectors above. We specify the signs also for the subsequent uses with
varying auxiliary centre. Put \(j=r-2\), let \(w_d\) reverse
the \(d\) coordinates, and use the Whittaker characters
attached to \(\psi,\psi_{\rm a}=\psi^{-1},\psi\) for
\(W_i,W',W''\), respectively. Take the positive Fourier
kernel \(\psi(vx)\) with self-dual measure. In (4) use the
row \((1,u,-v)\) with weight \(\varphi(u)\varphi_1(v)\).
Writing \(\bar n(x)=\left(\begin{smallmatrix}1&0\\x&I_j\end{smallmatrix}\right)\)
for a column \(x\), the first entry of
\((u,-v)(t\diag(1,h)\bar n(x))^{-1}\) is
\(t^{-1}(u+vx)\). Thus (5) uses
\(\widehat\varphi(t^{-1})\widehat\varphi_1(t^{-1}x)\)
and (10) uses \(\widehat\varphi_1(x)\). The reflection
of \(v\) leaves the valuation bounds in (19)--(21) unchanged.

Indeed in the adjacent equation (1)--(3) for \(W',W''\)
right translate \(W'\) by \(\diag(1,w_j)\bar n(x)w_{j+1}\).
On the transformed side the substitution \(g\mapsto gw_j\)
gives \(W'(\diag(1,g)\bar n(x)w_{j+1})W''(g)\).
On the original side use
\[
 w_{j+1}\diag(1,w_j)\bar n(x)w_{j+1}
 =\diag(w_j,1)
 \begin{pmatrix}I_j&w_jx\\0&1\end{pmatrix}.
\]
The first function there is \(H'(g)\psi^{-1}(e_jgx)\),
where \(e_j\) is the last row of \(I_j\) and \(H'\) is
as in (16). Integration against \(\widehat\varphi_1(x)\)
therefore gives \(\varphi_1(e_jg)\). In our convention
the multiplier in (14) is
\(\omega_\tau(-1)^j\gamma(s+1/2,\Sigma\times\tau,\psi_{\rm a})\).
Changing from \(\psi\) to \(\psi_{\rm a}\) multiplies
the gamma factor by
\(\omega_\Sigma(-1)^j\omega_\tau(-1)^{j+1}\).
For \(j=2\) with fixed centre this is just \(\delta(-1)\).

We now use \eqref{eq:calculation-12} in place of their equation (15). In their equations (16)--(17) prescribe the compact-modulo-\(N_2\) Kirillov function \(H'\) on \(\GL_2\) supported on \(\varpi^{-\kappa}N_2K_2(f)\), with constant value \(c\ne0\) on \(\varpi^{-\kappa}K_2(f)\) and its required left Whittaker transformation elsewhere. On the overlap the left character is trivial on \(N_2(\OO_F)\); in (13) the last-row function supplies the inverse \(\delta(k_{22})^{-1}\) on the shell, and the auxiliary representation has central character \(\delta\). Such a function belongs to the restriction of the Whittaker model of \(\Sigma\) to the mirabolic. In their equation (18) take
\begin{equation*}
\fitmath{.987\linewidth}{\varphi_1(x,\varpi^{-\kappa}d)=\delta(d)^{-1}
 \quad\text{for }x\in\pp^{-\kappa+f},\quad d\in\OO_F^\times,}
\end{equation*}
zero elsewhere. In (14) the shift \(s+1/2\) and character change in \eqref{eq:calculation-12} supply \(C\delta(-1)q^{-\kappa}q^{-2\kappa s}\), while the central shell of \(H'\) supplies \(q^{2\kappa s}\delta(\varpi^{-\kappa})\). Consequently a single nonzero \(c\), absorbing also the common convention factors and quotient measure, gives (13) for every \(\tau\). The Fourier transform of \(\varphi_1\) is supported on \(v(\widehat x)\ge\kappa-f\) and \(v(\widehat y)\ge\kappa-\max(1,a(\delta))\). For large \(L\) both coordinates have grade at least \(f\). This proves (8), while unit homogeneity gives (7). In (5) the scalar unit \(t\) contributes
\(\delta(t)\omega_\Sigma(t)\). The two Fourier cutoffs
supply \(\omega_\Sigma(t^{-1})\) and \(\delta(t^{-1})\),
respectively. The scalar unit-shell character in (6) has
conductor at most \(L\), so the inverse Fourier transform
\(\varphi\) has support \(v(u)\ge-L\). If \(\varphi(u)\varphi_1(x,y)\ne0\), the three last-row entries of the final lower unipotent in their equations (19)--(21) therefore have grades at least
\begin{equation*}
\fitmath{.987\linewidth}{v(y^{-1})\ge\kappa,\qquad v(uy^{-1})\ge\kappa-L=2(1+t),
 \qquad v(xy^{-1})\ge f.}
\end{equation*}
All are at least \(f\) in the asserted ranges. Hence the
original test integrals agree, as the two source vectors agree
on \(P_4Z_4K_4(f)\).

We detail the separation in (9)--(13) of \cite[\S4.4]{JS85}
also for the larger levels used below. The average \(F_0\)
in (11) has right character \(\delta(k_{22})^{-1}\) on
\(K_2(f)\). Subtract the function on \(N_2K_2(f)\) with
this right character, opposite left Whittaker character and
value one at the identity, extended by zero. Normalize \(c\)
in the shell above so that the right side of (14) gives
exactly the pairing with this target. Indeed after projection
of the auxiliary Whittaker function to the \(\delta(k_{22})\)
space the shell integral is a fixed nonzero multiple of its
value at one, with \(q^{2\kappa s}\) cancelling the spectral
power. This holds for the whole projected space.

The difference has zero pairing on each determinant shell
against every generic test. To see this, (10) and the compact
average are finite sums of restrictions of smooth Whittaker
functions at \(\diag(1,g)\). For \(g=n\diag(a,b)k\), with
\(k\) integral invertible, the simple roots bound
\(|1/a|\) and \(|a/b|\) from above. Thus each fixed
\(v(ab)\) gives compact support modulo \(N_2\). Compare
Laurent coefficients in (13). If the central character on
units differs or the conductor exceeds \(f\), the projection
is zero by the newvector criterion. In the remaining case
an unramified twist adjusts the central character to \(\delta\)
by taking a square root of the uniformizer ratio. This only
rescales each shell by a nonzero constant. Consequently
\cite[Lemma~3.2]{JS85} applies separately to every shell.
It gives (12), with no compactness assumption on the entire
restriction. Equation (9) now gives the same nonzero multiple
of the value at one for both sources. This proves equality of the two gamma factors against \(\Sigma\). Multiplicativity and the already matched high scalar factor \eqref{calc:308a} for \(\lambda\) cancel it, giving equality against \(\sigma\). See \cite[\S4.4, pp.~327--331]{JS85}.

\proofstep{3}{Rank-two tests with bounded conductor}\hypertarget{proofstep:294338}{} 

Every generic rank-two representation of conductor at most four and tame central character has breaks at most one. For a supercuspidal of positive depth \(u\) the conductor is (2+2u). In a principal series, if any inducing character is wild the other has the same positive break because their product is tame. For a Steinberg twist, odd residue characteristic and the tame square of the scalar imply that the scalar itself is tame. Therefore for \(t>2\), apply \cite[4.6]{DeligneHenniart} to \(T_\tau-1-\delta\) with twisting representation \(S\). All Euler and monodromy corrections disappear after the tensor product, as inertia has no invariants. The compact quadratic comparison is Lemma~\ref{lem:two-dihedral} for supercuspidals, ordinary multiplicativity for principal series, and the standard segment factorization with trivial Euler corrections for Steinberg. This proves \eqref{eq:calculation-11}. Another application to the tame virtual input \(A-3-\delta\) gives the stated arithmetic quartic answer for every \(t>0\). See \cite[Theorem~4.6]{DeligneHenniart}.

At \(t=2\) under the second hypothesis only tests with break exactly one remain. Such a principal series has support \(\nu,\delta/\nu\) of height one. Such a supercuspidal is induced from the unramified quadratic \(E\). To see this, odd residue characteristic gives a quadratic induction presentation. A ramified quadratic presentation by \(\nu\) would have \(a_F(\Ind\nu)=1+a_K(\nu)=4\), so \(\nu\) would be nontrivial on \(U_K^2/U_K^3\). Its restriction to \(F^\times\) is tame because the inducing discriminant and the determinant are tame. But \(U_F^1\) maps onto \(U_K^2/U_K^3\), a contradiction. Hence in either case the restriction of \(T_\tau\) to \(W_E\) is a pair of characters \(\nu_1,\nu_2\), with product \(\delta_E=\delta\circ N_{E/F}\). In the split case they are norm lifts of ground characters. In the induced case they are Frobenius conjugate.

For the following Tate computation use an additive character \(\Psi_F\) of conductor ideal \(\pp_F\), and let \(\Psi_E=\Psi_F\circ\Tr_{E/F}\). Scaling the factor in \eqref{eq:calculation-11} is legitimate since both sides have the same determinant. Write \(\theta(1+x)=\Psi_E(C(x-x^2/2))\) for \(x\in\pp_E\), with \(v(C)=-2\). Indeed the truncated logarithm identifies \(U_E^1/U_E^3\) with \(\pp_E/\pp_E^3\) in every odd residue characteristic. Likewise \(\nu_j(1+x)=\Psi_E(z_j x)\), \(v(z_j)\ge-1\). All coefficients are determined modulo \(\OO_E\). Choose representatives with \(z_2=-z_1\) since \(\nu_1\nu_2\) is tame. For the principal series \(z_1\) may be chosen in \(F\). In the induced case \(z_1^q\equiv-z_1\) on the leading residue grade (superscript here means residue Frobenius on \(\varpi z_1\)). Thus \(\varpi^2z_1^2\bmod\pp_E\in k_F\) in both cases.

For a character \(\nu\) of height at most one with such coefficient \(z\), the exact central Tate quotient is
\begin{equation}\label{eq:calculation-13}
\fitmath{.86\linewidth}{\frac{w_E(\theta\nu,\Psi_E)}{w_E(\theta,\Psi_E)}
 =\nu(C)^{-1}\Psi_E\!\left(-\frac{z^2}{2C}\right).}
\end{equation}
Indeed in the unit Gauss sum based at \(C\), integration over \(U_E^2/U_E^3\) forces the outer residue unit to be one. On that residue disk one obtains \(\Psi_E(Cx^2/2-zx)\), \(x\in\pp_E/\pp_E^2\). Translating \(x\mapsto x+z/C\) gives the indicated quotient. The epsilon prefactor contributes \(\nu(C)^{-1}\). In conductor normalization \(\Psi_F\) above, \(\Sw(\det S)<2\) is exactly \(v(\Tr_{E/F}C)\ge-1\): on \(U_F^2\), the discriminant is trivial and the central character is \(\theta|_{F^\times}\). Thus \(v(\Tr_{E/F}C^{-1})\ge3\). As \(z_1^2\) on its leading grade is ground rational and the error has valuation at least \(-1\), it follows that \(\Psi_E(-z_1^2/C)=1\).

Multiply \eqref{eq:calculation-13} for both \(\nu_j\). The two endpoint character evaluations give \(\delta_E(C)^{-1}\), which is the quotient for the tame twist \(\theta\delta_E\). The two additive terms multiply to \(\Psi_E(-z_1^2/C)=1\). Induction to \(F\) introduces the same squared lambda constant on both sides. The rank-two quadratic comparison now gives \eqref{eq:calculation-11}, including its full sign. The exponent is (4(1+2)=12) since tensoring by the shallower characters leaves each height at two. This completes the second range.
\end{proof}

\begin{proposition}[All positive-depth tests of a depth-zero quartic]\label{calcs:A3.5}\label{calc:308d}
Let \(A\) be a regular irreducible depth-zero quartic Weil
representation over a nonarchimedean local field \(F\), let
\(\Pi\) be its level-zero supercuspidal representation, and put
\(\delta=\det A=\omega_\Pi\). For every irreducible quadratic
parameter \(S\) of depth \(t>0\) with local correspondent \(\sigma\),
\begin{equation}\label{eq:calculation-14}
 \fitmath{.86\linewidth}{\gamma(s,\Pi\times\sigma,\psi)
 =\gamma(s,S,\psi)^3\gamma(s,\delta S,\psi)
 =\gamma(s,A\otimes S,\psi).}
\end{equation}
The pair Euler factors and their duals are one. The assertion holds in every residue characteristic.
\end{proposition}
\begin{proof}
Since the Euler factors are trivial, the asserted identity gives
the full signed epsilon comparison, including \(S=T^\vee\). In
particular it covers every unramified quadratic CM test of positive
integral depth, with arbitrary determinant. In odd residue
characteristic we need only the local rank-two pair comparison.
The final section derives the auxiliary comparisons in arbitrary
residue characteristic from the local rank-two standard
correspondence.

We use an additive character \(\psi\) of conductor ideal \(\pp\), so its restriction to \(\OO_F\) defines a nontrivial character of the residue field \(k\). Write \(K_m^1=1+\pp M_m(\OO_F)\). For this normalization an isoclinic positive-depth Weil representation \(D\) has epsilon exponent \(\Sw D\), that is, its epsilon factor is a constant times \(q^{-s\Sw D}\). The result for every additive character follows from the common determinant. Unramified absolute-value twists may be removed while constructing the representations.

\proofstep{1}{Comparison by nilpotent companions}\hypertarget{proofstep:301171}{}  In ranks three and four the same positive-depth test has identical compact factors on any two unitary generic sources of the same tame centre admitting \(\psi\)-Whittaker vectors fixed by the first principal congruence with value one at identity. The rank-three proof is Step~(5) of Proposition~\ref{calc:307br}, using the same nilpotent companion on both sides. For its right \(N(\OO)\)-law project to the upper generic character. The value at identity is preserved by left equivariance and the first congruence is normal. This applies in particular to \(\tau\boxplus1,\ 1\boxplus1\boxplus\omega_\tau\) for a tame supercuspidal \(\tau\), by the open-cell section in the last paragraph on the auxiliary tame comparison below. Cancelling the common scalar factor proves the tame quadratic against wild quadratic comparison by multiplicativity and \cite[4.6]{DeligneHenniart}, without a quadratic pair input.

In rank four use the integral and ramified charts of
Steps~3 and~2, respectively, of Lemma~\ref{calcs:D1.1}, with the nilpotent \(J=J_4\) on \(1,W,W^2,W^3\) modulo \(W^4\) in place of either source, \(\Phi=W^4\). The rank-four seed is only required to be right fixed on the first congruence and normalized at one. The projections and support cuts there use right trace characters, not cuspidality. We detail why both sources have the same projected values for each integral, since the direct factor must be nonzero.

1. At integral test depth \(h>0\) take \(X=\varpi^h J\), \(\delta_{\rm chart}=1\), in the scaled powers, then group as \(1,X,g(X),Xg(X)\). In the notation of that chart \(n\) is a unit and \(B=Z^4\). Before grouping, conjugating a lower triangular increment of depth \(\ell=\lceil h/2\rceil\) back to the original coordinates multiplies its \(ik\) entry by \(\varpi^{(i-k)h}\) for \(i\ge k\). Thus it belongs to the first congruence. Upper-times-lower elimination gives identical raw values throughout \(K_\ell^{(4)}\) in grouped coordinates because the grouping is integral and the two upper laws are identical. In particular the full ordinary law at \(b=\lfloor h/2\rfloor+1\) and the extra upper law at \(\ell\) have the prescribed values, so the \(H_4\)-projections retain value one. The test verification, including a dominating scalar, is exactly that of the integral chart. Its direct support and the source cuts give a positive quotient volume. Dually both models have the same column cut and the same \(y=k(-M_B^{-1})\) modulo \(N_2\). In the projected value the product \(p_i y_i\) there lies in \(K_\ell^{(4)}\), and \(R\) in original coordinates is
\(nI+p\varpi^hJ+\varpi^{2h}J^2\)
where \(p\) is the linear coefficient of \(g\). It acts on the raw vectors by their common centre at \(n\). Thus the entire projected integrands agree, including the middle contributions when \(h\) is even.

2. At test Swan \(2t-1>0\) use \(X=\varpi^t J,\ \delta_{\rm chart}=\varpi\). In the powers \(1,X,X^2/\varpi,X^3/\varpi\) the scaling exponents are \(c_i=(0,t,2t-1,3t-1)\), and the auxiliary weights are \(w_i=(0,1,0,1)\). The grouped change preserves the auxiliary chain, \(B=Z^4/\varpi^2\) is a field unit and \(R\) is an auxiliary automorphism. For a lower triangular entry \(i\ge k\) from the auxiliary radical power \(t\) the physical valuation is at least
\begin{equation*}
\fitmath{.987\linewidth}{\left\lceil (t+w_k-w_i)/2\right\rceil+c_i-c_k\ge1 .}
\end{equation*}
Indeed the \(c_i\) are nondecreasing and the only off-diagonal tie occurs at \(t=1,\ i=3,k=2\) in one-based indices, where the ceiling is one. Thus upper-times-lower elimination again gives identical raw values. The cross term has grade at least \(2t+1\) after multiplication by \(X\), so this is the full prescribed trace character. The direct projection gives the same nonzero volume by the period-two test cut, and the dual column and translate are precisely those of that chart. The endpoint in original coordinates is
\((n/\varpi)I+p\varpi^{t-1}J+\varpi^{2t-1}J^2 .\)
As \(v_F(n)=1,\ v_F(p)\ge1\), the common centre again suffices even at \(t=1\).

All measures, powers of determinants, coordinate and additive-character changes in the two comparisons agree since they use identical matrices and the centres coincide. The functional equation proves equality of the signed factors. Apply to \(\Pi\) and \(1\boxplus1\boxplus1\boxplus\delta\), whose normalized vectors are constructed just below. Multiplicativity and \cite[4.6]{DeligneHenniart} for \(A-3-\delta\) give \eqref{eq:calculation-14}. This proof is uniform in the field characteristic and avoids the auxiliary highly ramified character and the separation step used in Proposition~\ref{calc:308c} and in the adjoint functional-equation argument below.

\proofstep{2}{Whittaker vectors fixed by the principal congruence subgroup}\hypertarget{proofstep:305941}{} 

Let \(P_m\) be the mirabolic subgroup and \(N_m\) the upper unipotent. Write \(\bar\vartheta(n)=\bar\psi(\sum_i n_{i,i+1})\) over \(k\), and \(\vartheta\) for the same formula with \(\psi\) over \(F\). The finite \(P_m(k)\)-representation
\(D_m=\Ind_{N_m(k)}^{P_m(k)}\bar\vartheta\)
is irreducible. Its restriction to \(N_m(k)\) has no linear character \(\bar\psi(\sum_i a_i n_{i,i+1})\) with any \(a_i=0\), and each such character with all \(a_i\ne0\) occurs once. Here is a proof of both assertions. In \(P_m=\GL_{m-1}\ltimes V_m\), \(V_m=k^{m-1}\) is the last column. Induction in stages first forms \(D_{m-1}\) on the stabilizer \(P_{m-1}\) of the nonzero character \(v\mapsto\bar\psi(v_{m-1})\), then induces the resulting representation of \(P_{m-1}V_m\). All nonzero characters of \(V_m\) form one orbit. Distinct weight spaces are disjoint and each is irreducible for its stabilizer, which proves irreducibility by induction. A linear \(N_m\)-character of the indicated form has trivial \(V_m\)-weight if \(a_{m-1}=0\). If \(a_{m-1}\ne0\), its weight space is a conjugate of \(D_{m-1}\) by a diagonal matrix normalizing \(N_{m-1}\). Apply induction to the remaining simple-root coefficients. The rank-one starting representation is trivial.

Put \(B=1\boxplus1\boxplus1\boxplus\delta\). After unitary normalization it is irreducible and generic. Both \(\Pi\) and \(B\) have a \(K_4^1\)-fixed vector \(v\) such that the Whittaker functional \(\ell\) for \(\vartheta\) satisfies \(\ell(v)\ne0\). For \(\Pi\) use the compact induction from \(F^\times\GL_4(\OO_F)\). On the inducing finite cuspidal subspace the Whittaker functional is its nonzero finite Whittaker functional, as one sees by integrating its compactly supported coefficient over \(N_4(\OO_F)\backslash N_4(F)\). For \(B\), use the induced section supported on \(B_4(F)w_4K_4^1\) with value one at \(w_4\), where \(B_4\) is the upper Borel. The inducing characters are tame, making the section well defined. The Jacquet integral at the identity is the volume of \(N_4(F)\cap K_4^1\). Indeed \(w_4n\in B_4w_4K_4^1\) means \(n\in B_4^-K_4^1\), and the lower-times-upper decomposition of the principal congruence subgroup gives \(N_4\cap B_4^-K_4^1=N_4\cap K_4^1\). This compact integral gives the value even after continuation of the inducing characters.

Project each such vector onto the \(\bar\vartheta\)-character of \(N_4(k)\) and normalize \(\ell(v)=1\). The projection preserves its nonzero functional value. Its finite mirabolic span, being a nonzero quotient of \(D_4\), is \(D_4\). For \(W_v(g)=\ell(\pi(g)v)\), the two resulting vectors have identical restrictions to \(P_4(\OO_F)\) by the one-dimensional Whittaker line and functional of \(D_4\).

In fact the two restrictions to \(P_4(F)\) agree, and vanish outside \(N_4(F)P_4(\OO_F)\). Write an element using Iwasawa decomposition as \(n a k\) with \(k\in P_4(\OO_F)\) and \(a=\diag(a_1,a_2,a_3,1)\). The functional \(v'\mapsto\ell(\pi(a)v')\) on the entire finite \(D_4\) transforms under \(N_4(\OO_F)\) by simple-root coefficients \(a_i/a_{i+1}\). If any coefficient has negative valuation this character is nontrivial on \(N_4(F)\cap K_4^1\), which acts trivially. If all coefficients are integral but one is a nonunit, the finite assertion just proved forces the functional to vanish. Otherwise every \(a_i\) is a unit. This gives the support and equality on the full mirabolic. Hence these two vectors \(W_{i,0}\) agree on \(P_4(F)Z_4(F)K_4^1\), are both right \(K_4^1\)-invariant and have common value one at the identity.

\proofstep{3}{Adjoint functional equation and congruence averaging}\hypertarget{proofstep:309661}{} 

Take a unitary character \(\lambda\) of conductor \(L\) sufficiently large compared to \(a(\det S)\), and let \(\Sigma=\sigma\boxplus\lambda\), an irreducible generic rank-three representation. Its central character has conductor \(L\). Let \(H=K_2^1\). A generic rank-two representation \(\tau\) with \(H\)-invariants has depth zero. Its rank-two datum \(T_\tau\) has tame Weil part, including in the Steinberg case. This follows from the ordinary rank-two principal-series, Steinberg and depth-zero compact-induction classifications. In particular \(\omega_\tau\) is trivial on the first units. The quadratic pair comparison from the calculations in odd characteristic, or the last section in arbitrary residue characteristic, and multiplicativity give the compact factors against \(\sigma\) and \(\lambda\) as their Weil counterparts. In the Steinberg case both wild tensor factors have zero inertia invariants, so there is no monodromy correction.

Use the reflected row of Proposition~\ref{calc:308c}
and put \(\psi_{\rm a}=\psi^{-1}\) in the inner functional
equation. Here the factor \(\omega_\tau(-1)\) for changing
the additive character can vary with \(\tau\), so we include
it in the choice of shell.
There is \(Y\in F^\times\), independent of \(\tau\), with \(v(Y)=-\kappa\), such that
\begin{equation}\label{eq:calculation-15}
\fitmath{.86\linewidth}{\gamma(s,\Sigma\times\tau,\psi_{\rm a})
 = C\,\omega_\tau(Y)^{-1}q^{-2\kappa s},\qquad
 \kappa=\Sw S+\Sw\lambda=2t+L-1,}
\end{equation}
for every \(\tau\) with \(H\)-invariants. To check the scalar class, use \(D=S\) or \(D=\lambda\). For tame quasicharacters \(\xi\), the map \(b_D(\xi)=\epsilon(1/2,D\xi,\psi_{\rm a})/\epsilon(1/2,D,\psi_{\rm a})\) is multiplicative by \cite[4.6]{DeligneHenniart} applied to \(\xi+\xi'-1-\xi\xi'\). Its value at an unramified character with \(\xi(\varpi)=z\) is \(z^{\Sw D}\) in the chosen conductor convention. Duality of the finite abelian group \(k^\times\) then gives \(b_D(\xi)=\xi(Z_D)\) for a class \(Z_D\in F^\times/U_F^1\) of valuation \(\Sw D\). Another application to \(T_\tau-1-\omega_\tau\) gives \(\eps(s,D\otimes T_\tau,\psi_{\rm a})=\eps(s,D,\psi_{\rm a})^2\omega_\tau(Z_D)\). Take \(Y=(Z_SZ_\lambda)^{-1}\) with either choice of lifts. All the Euler factors in \eqref{eq:calculation-15} are one. See \cite[Theorem~4.6]{DeligneHenniart}.

We use the two adjacent-rank functional-equation integrals \(I_i,J_i\) of \cite[\S4.4]{JS85} for \(r=4,\chi=1\) and the test \(\Sigma\). Equations (4)--(5), (9)--(10), (14), and (19)--(21) of that paper are changes of variables and functional equations for the additive character. We use their integrals with \(K_4^1,H\) and the following test functions in place of the subgroups and shells in their equations (6)--(8), (11)--(13), (16)--(18). Take
\begin{equation}\label{eq:calculation-16}
\fitmath{.86\linewidth}{\widehat\varphi(z)=\omega_\Sigma(z)\mathbf 1_{U_F^1}(z),\qquad
 \varphi_1(x,y)=\mathbf 1_{Y\pp}(x)\mathbf 1_{Y U_F^1}(y).}
\end{equation}
The first unit restriction ensures the diagonal \(z^{\pm1}\) in their (5) acts through \(K_4^1\), and \(\delta\) is trivial on the same set. The factor \(\omega_\Sigma(z)\) removes the remaining centre in the \(z\)-integral as in their (6), since the two central characters coincide and are trivial on the first units. The second cutoff and its Fourier transform are invariant under simultaneous multiplication by a first unit, giving the required homogeneity in (7). Its Fourier support has both coordinates in \(Y^{-1}\OO_F\subset\pp\) since \(\pp\) is the conductor ideal of \(\psi\). The lower unitriangular matrix in (8) is therefore in the principal congruence subgroup. Consequently (5) gives (9), up to the common nonzero first-unit volume.

Average the resulting \(F\) in (10) on the right over \(H\) with normalized Haar measure to form \(F_0\). The integral (9) is unchanged since \(\diag(I_2,H)\subset K_4^1\). In (16) prescribe \(H'(g)=W'(\diag(g,1)\diag(w_2,1))\) supported on \(Y N_2 H\), constant \(c\ne0\) on \(Y H\) and with the required opposite left Whittaker character. This is well defined because \(\vartheta|_{N_2\cap H}=1\), and the compact-modulo-\(N_2\) Kirillov space embeds in the restriction of the Whittaker model of \(\Sigma\). In (14) the factor \(\omega_\tau(-1)^{r-2}\) is one. On the support \(g=Y n h\), the last row of \(h\in H\) ensures \(\varphi_1(\eta_2g)=1\). Indeed \(\eta_2n=\eta_2\). The scalar \(Y\) supplies \(\omega_\tau(Y)q^{2\kappa s}\) from \(W''(g)|\det g|^s\), exactly cancelling the \(\tau\)-dependence and power in \eqref{eq:calculation-15}. The shift by \(1/2\) contributes only a common nonzero constant. Choose \(c\) so that the analog of (13) is
\begin{equation}\label{eq:calculation-17}
\fitmath{.86\linewidth}{\int_{N_2\backslash\GL_2}F_0(g)W''(g)|\det g|^s\,dg
 =\int_H W''(h)\,dh .}
\end{equation}
This holds for all \(W''\) of every generic \(\tau\) with \(H\)-invariants. For any other generic \(\tau\), projection onto the \(H\)-invariants on both sides is zero, so \eqref{eq:calculation-17} holds for all generic representations with completely unrestricted central characters.

The coefficient argument of \cite[\S3.3]{JS85} now yields \(F_0(nh)=\vartheta(n)^{-1}\) on \(N_2H\) and \(F_0=0\) elsewhere, up to the fixed quotient-volume normalization. Explicitly (10) is a finite sum of restrictions \(h\mapsto W_j(\diag(1,h))\), and the right \(H\)-average has the same property. At \(h=n\diag(a,b)k\), simple-root equivariance and smoothness bound \(|a|^{-1}\) and \( |a/b|\) from above uniformly on the support. At fixed \(v(ab)\) this bounds both valuations on both sides. The support on each determinant-valuation shell is therefore compact modulo \(N_2\). Subtract the displayed target, take coefficients of \(q^{-s}\) in \eqref{eq:calculation-17}, and apply the separation lemma \cite[Lemma~3.2]{JS85} to each compactly supported coefficient. This uses the lemma for the full space of generic Whittaker tests. Thus (9) is the same nonzero constant times \(W_{i,0}(1)=1\) for \(i=1,2\). See \cite[\S\S3.2--3.3, 4.4, pp.~325--331]{JS85}.

For the original integrals, \eqref{eq:calculation-16} gives \(v(y)=-\kappa\), \(v(x/y)\ge1\). Translation invariance of \(\widehat\varphi\) under \(\pp^L\) gives \(v(u)\ge1-L\) on the support of \(\varphi\). Thus the three entries of the final lower unipotent in their equation (21) have valuations at least
\(v(y^{-1})\ge\kappa,\qquad v(uy^{-1})\ge 2t,\qquad v(xy^{-1})\ge1.\)
The integer \(2t=\Sw S\) is positive, so the lower unipotent lies in \(K_4^1\) even for Swan one. The preceding matrices in their equations (19)--(21) lie in \(P_4Z_4\). The common mirabolic vectors therefore give equal \(I_i\), while the \(J_i\) are equal and nonzero. The local functional equation yields \(\gamma(s,\Pi\times\Sigma)=\gamma(s,B\times\Sigma)\). \cite[Proposition~2.2]{JS85} and its proof give equality of the compact standard gamma factors of \(\Pi,B\) against \(\lambda\) for all sufficiently large \(L\), because their central characters coincide. Multiplicativity cancels them. Multiplicativity for the tame principal series \(B\) then gives the first equality in \eqref{eq:calculation-14}. Finally \cite[4.6]{DeligneHenniart} with \(A-3-\delta\) and the positive-depth \(S\) gives the second. The compact Euler factors are one for the unequal supercuspidal ranks and the arithmetic ones have no inertia invariants.

\proofstep{4}{Tame quadratic comparison in all residue characteristics}\hypertarget{proofstep:317119}{} 

It remains to establish \(\gamma(s,\sigma\times\tau)=\gamma(s,S\otimes T_\tau)\) for tame supercuspidal \(\tau\), from the local rank-two standard scalar comparison alone. For tame principal series this is multiplicativity. For a tame Steinberg twist this is the standard segment formula, because tensoring the wild \(S\) leaves both Euler factors one. For a tame supercuspidal \(\tau\) of central character \(\rho\), compare the two tame rank-three generic representations \(P=\tau\boxplus1\) and \(Q=1\boxplus1\boxplus\rho\) against \(\sigma\).

The finite mirabolic construction above gives common Whittaker vectors of value one and level \(K_3^1\). For \(P\), the requisite nonzero value of the Whittaker functional on its \(K_3^1\)-fixed space can be seen on the section supported on the open parabolic cell \(P_{(2,1)}wK_3^1\), with value at \(w\) the \(K_2^1\)-fixed vector of \(\tau\) having nonzero Whittaker value. Choose the relative Weyl element which interchanges the two blocks while preserving the positive roots inside each block. The open-cell Jacquet integral uses the upper unipotent radical \(V\) opposite to \(w^{-1}P_{(2,1)}w\); the intersection \(V\cap w^{-1}P_{(2,1)}wK_3^1=V\cap K_3^1\) follows from the two-block lower-times-upper decomposition of \(K_3^1\). The integrand on that compact subgroup is the prescribed nonzero Levi Whittaker value. Finite projection and the support of \(D_3\) prove equality on \(P_3Z_3K_3^1\) exactly as above.

In Jacquet--Shalika now put \(r=3\), \(H=U_F^1\), and take \(\Sigma=\sigma\) directly. A rank-one test with \(H\)-invariants is a tame character \(\xi\). By the scalar correspondence and the character \(b_S\) defined above,
\begin{equation*}
\fitmath{.987\linewidth}{\gamma(s,\sigma\xi,\psi_{\rm a})=C\,\xi(Z_S)q^{-\kappa s},\qquad
 \kappa=\Sw S=2t,\quad v(Z_S)=\kappa .}
\end{equation*}
The additional sign of (14) is now \(\xi(-1)\). Taking \(Y=-Z_S^{-1}\) cancels both unit characters on the \(YU_F^1\) shell. In \eqref{eq:calculation-16} omit the \(x\)-coordinate, use the same \(\widehat\varphi\) with \(\omega_\Sigma=\omega_\sigma\), and take \(\varphi_1(y)=\mathbf1_{YU_F^1}(y)\). The Fourier support of \(\varphi_1\) lies in \(\pp^\kappa\subset\pp\), and coefficient separation is now just rank-one character separation. In their equation (21) the required entries are \(y^{-1}\) and \(uy^{-1}\). Set \(M=\max(1,a(\det S))\). Then \(v(y^{-1})=\kappa\ge1\) and \(v(uy^{-1})\ge\kappa+1-M\ge1\). Indeed the last upper break of the determinant is at most \(t\), and its positive breaks are integers. For \(t=1/2\) this gives \(M=1\), and for \(t\ge1\) it gives \(M\le1+\lfloor t\rfloor\le2t\). Thus exactly the same two integral comparisons prove \(\gamma(s,P\times\sigma)=\gamma(s,Q\times\sigma)\). Cancel the common scalar factor by multiplicativity. The remaining \(\gamma(s,S)\gamma(s,\rho S)\) is the arithmetic answer by \cite{DeligneHenniart} for the tame virtual \(T_\tau-1-\rho\). This verifies the auxiliary assertion and completes the proof for all residue characteristics.
\end{proof}

\subsection{Regular leading characters in odd residue characteristic}\label{app:B1}

In odd residue characteristic a minimal normalized depth has denominator one, two or four. The simple leading cases are evaluated first. The repeated quadratic primary cases require a second coefficient and are treated in \S\ref{app:B2}.

\begin{lemma}[The common block integral over a valuation ring]
The companion-matrix elimination of
Lemma~\ref{calcs:C1.1} and Proposition~\ref{calcs:C1.2}
applies over every nonarchimedean local field with the
opposite Whittaker characters and the extra row on the direct
side. The dual translation has central sign \(-1\), canceled
by the functional equation. The support bounds depend on the
lattice in the given row.
\end{lemma}

\begin{proof}
\proofstep{1}{Common integral for companion matrices}\hypertarget{proofstep:321084}{} 
Let \(W,W_\tau\) have characters \(\psi,\psi^{-1}\)
respectively, with \(\psi\) of conductor ideal \(\pp_F\).
Write \(w_i\) for reversal in rank \(i\), and \(d\dot h\)
for the invariant measure on \(N_2\backslash\GL_2(F)\).
In \cite[Theorem~2.7(iii)]{JPSS} take \(j=1\). The direct side is
\[
 I(s)=\int\!\!\int_{F^2}
 W\left(\begin{pmatrix}h&0\\ X&I\end{pmatrix}\right)
 W_\tau(h)|\det h|^{s-1}\,dx\,d\dot h,\qquad
 X=\begin{pmatrix}x_1&x_2\\0&0\end{pmatrix},
\]
with self-dual \(dx\). The dual index is zero. Since
\(w_4\diag({}^th^{-1},w_2)=
 P_0(y)=\left(\begin{smallmatrix}0&I\\y&0\end{smallmatrix}\right)\)
for \(y=w_2{}^th^{-1}\), the equation reads
\[
 \omega_\tau(-1)^3\gamma(s,\Pi\times\tau,\psi) I(s)
  =\int W(P_0(y)) W_\tau(y)|\det y|^s\,d\dot y ,
\]
where \(\Pi\) is the source of \(W\). Indeed the change of
variable is the automorphism \(h\mapsto w_2{}^th^{-1}w_2\)
followed by right translation by \(w_2\). The automorphism preserves the maximal
compact subgroup and sends \(n(x)\) to \(n(-x)\) in \(N_2\),
so it preserves the quotient measure.

Let \(f\) be monic quartic, \(g=Z^2+pZ+n\) and
\(G\) the companion of \(g\) in the basis \(1,Z\). Divide
\[
 g^2-f=(v_0+v_1 Z)g+u_0+u_1 Z,\qquad
 v_1=2p-[Z^3]f .
\]
In the basis \(1,Z,g,Zg\) modulo \(f\), multiplication by \(g\)
has blocks \(\left(\begin{smallmatrix}0&U\\ I&V_1\end{smallmatrix}\right)\).
Indeed its last two columns are \(g^2,Zg^2\), so
\(U=(u_0+u_1G)(I+v_1E_{12})=-f(G)(I+v_1E_{12})\).
Whenever \(f,g\) are coprime, putting \(k=yU\) gives
\[
 \begin{pmatrix}0&I\\ y&0\end{pmatrix}
 \begin{pmatrix}0&U\\ I&V_1\end{pmatrix}
 =\begin{pmatrix}I&V_1k^{-1}\\0&I\end{pmatrix}\diag(I,k).
\]
Denote the multiplication matrix by \(M_g\), and put
\(W_*(z)=W(zM_g^{-1})\). Right translation gives
\(d\dot y=d\dot k\), and
\[
 W(P_0(y))=\psi((V_1k^{-1})_{21})W_*(\diag(I,k)),\qquad
 |\det y|^s=|\det U|^{-s}|\det k|^s.
\]
The other vector has argument
\(y=-k(I-v_1E_{12})f(G)^{-1}\), so the scalar minus
cancels \(\omega_\tau(-1)^3\). No eigenvector law for
\(M_g\) is needed for this identity. For the pairing
\(\psi(\tr XY)\)
the bound \(X_{ij}\in\pp_F^a\) gives the dual bound
\(Y_{ji}\in\pp_F^{1-a}\) entry by entry. The lattice
bounds, phase errors and determinant volumes are checked
in the respective charts. On the arithmetic side use
\eqref{eq:loc-whole-shell}.
\end{proof}

\begin{proposition}[Scalar factors of regular tame quartics]\label{calcs:B1.1}
Let \(F\) have odd residue characteristic, let \(F_4/F\) be unramified quartic, and let \(A=\Ind_{F_4/F}\eta\), with \(\eta\) tame and regular on residue units. Match it to the depth-zero compact induction from \(F^\times\GL_4(\OO_F)\) of the finite cuspidal of Green label \(\alpha=\bar\eta\), extended by the central value \(-\eta(\varpi_F)\) at the uniformizer. This is a bijection on these classes, compatible with the determinant and with every signed standard twist:
\begin{equation}\label{calc:308a}
\fitmath{.86\linewidth}{\gamma(s,\Pi\otimes\mu,\psi)
                    =\gamma(s,A\otimes\mu,\psi) .}
\end{equation}
The same holds on their scalar translates; tests of rank two built out of characters, including a special segment, follow by multiplicativity as in Lemma~\ref{rev-all-normalizations}.
\end{proposition}
\begin{proof}
Indeed tame inertia is cyclic on a finite quotient. Its regular orbit under Frobenius has length four and its stabilizer is the unramified quartic Weil subgroup, giving the stated arithmetic classification. The finite cuspidal depth-zero types and their scalar extensions have the same regular orbits and a free uniformizer value. The induction determinant on \(F^\times\) is the restriction of \(\eta\) times the determinant of the unramified permutation module, whose Frobenius is a four-cycle. Thus the residue and uniformizer parts of the determinant agree, and the construction is invertible.

\proofstep{1}{The finite matrix transform}
Use \(\psi\) of conductor ideal \(\pp_F\) with residue character
\(\Psi\), first with unitary inputs. Absorb a tame \(\mu\) into
\(\eta\) by norm. On the finite type this is the determinant
twist, and the central value at \(\varpi_F\) acquires
\(\mu(\varpi_F)^4\) on both sides. Write
\(\zeta=\alpha(\bar\mu\circ N_{k_4/k})\) and let \(\rho\)
be the resulting cuspidal of \(G=\GL_4(k)\), of character
\(\chi\). In the standard functional equation \cite{GJ} use
\(\Phi(X)=\chi(\bar X^{-1})\) on \(K=\GL_4(\OO_F)\), zero
elsewhere, and a coefficient of the type equal to one at identity.
The original integral is \(\operatorname{vol}(K)/\dim\rho\) by
orthogonality. The Fourier transform is supported on integral
matrices by translation invariance under \(\pp_F M_4(\OO_F)\).
There its value is
\[
 q^{-8}\sum_{X\in G}\chi(X^{-1})\Psi(\tr(X\bar Y)),
\]
since the self-dual volume of \(\pp_F\) is \(q^{-1/2}\).
If \(\bar Y\) is singular, average \(X\) on the right over the
unipotent radical of the parabolic stabilizing its image,
taking any proper nonzero subspace for the zero matrix. The phase is
unchanged and the average vanishes by cuspidality.
On \(K\), substitution and Schur's lemma give
\(\widehat\Phi(Y)=c\chi(\bar Y)\), with
\[
 c=\frac{q^{-8}}{\dim\rho}
      \sum_{X\in G}\chi(X^{-1})\Psi(\tr X).
\]
Thus the dual coefficient gives exactly \(c\) times the original
integral. There is no determinant power, and \(|c|=1\) by finite
Fourier inversion and Plancherel.

\proofstep{2}{The sum over the semisimple part}
Let \(T=k_4^\times\) in \(G\). In the notation of
Proposition~\ref{calcs:A3.2}, the dual character is
\(-R_T^G(\zeta^{-1})\). For \(z\in T\) write \(C=C_G(z)\).
The Green function \(Q_T^C\) satisfies
\[
 \frac1{|C|}\sum_{u\in C\ {\rm unipotent}}Q_T^C(u)=\frac1{|T|}.
\]
Indeed average \(R_T^C(\xi)\) over all characters of \(T\).
By the character formula \cite[Theorem~4.2]{DeligneLusztig}
this average is the Green function on unipotents and zero
elsewhere. Its inner product with the trivial character is
\(1/|T|\), since the rational group invariants in the Lang
calculation of Proposition~\ref{calcs:A3.2} give a single even
line with trivial torus action. This works also when
\(d=[k(z):k]<4\), in \(C=\GL_{4/d}(k_d)\) with the same torus.

In the character formula for \(G\) count each distinct
\(z\in T\) conjugate to the semisimple part once. There are
\(|G|/|C|\) choices of that part for fixed \(z\), and
\(\tr(zu)=\Tr_{k_4/k}z\) for every commuting unipotent \(u\).
Consequently
\[
 c=-\frac{q^{-8}|G|}{\dim\rho\,|T|}
       \sum_{z\in T}\zeta(z)^{-1}\Psi(\Tr_{k_4/k}z).
\]
Regularity gives Gauss sum modulus \(q^2\). Thus the positive
coefficient after the minus sign is \(q^{-2}\). This is the
centred Tate sum with the induction sign of the four-cycle,
since at this additive conductor the uniformizer exponent is zero.

\proofstep{3}{Wild twists and the choice of presentation}
For \(\Sw\mu=h>0\), use its ordinary coefficient \(c_\mu\)
of valuation \(-h\). In the same functional equation use
\(\psi(-\tr(c_\mu X))\) on \(1+X\) with
\(X\in\pp_F^b M_4(\OO_F)\), \(b=\lfloor h/2\rfloor+1\),
extended by zero. The determinant
twist cancels the phase since \(2b>h\). The dual support is
\(c_\mu(1+\pp_F^{h+1-b}M_4(\OO_F))\).
Both grades are at least one, even at \(h=1\).
The type coefficient and its inverse argument therefore give
the same integrals as for \(1\boxplus1\boxplus1\boxplus\omega_\Pi\)
with a normalized first-congruence coefficient, by the common
centre. The product has Swan \(4h\) and centred value
\(w(\mu)^4\omega_\Pi(c_\mu)^{-1}\). On the arithmetic side
use the strict half-range calculation in the proof of
Lemma~\ref{lem:loc-signed-descent} for the tame virtual
representation \(A-3\,\mathbf1-\det A\). The Euler factors are
one throughout. Unramified twisting and additive scaling now
give \eqref{calc:308a}.

Two presentations as scalar translates of tame data differ
by a tame scalar between the untwisted objects. Indeed a wild
scalar gives positive Swan on either side by the preceding
calculation. Tame twists have already been identified on the
finite label and the uniformizer. This gives independence and
injectivity on the translates, and the determinant and scalar
identities there follow by twisting.
\end{proof}

In the following bound the quadratic parameter \(S\)
is the irreducible parameter of the supercuspidal test.
For a sum of two lines the factors are instead computed
line by line by multiplicativity.

\begin{lemma}[Quadratic tests above the conductor bound]\label{calcs:B1.2}\label{calc:308e}
Let \(\Pi\) be a quartic supercuspidal representation in odd residue characteristic, with central character \(\delta\) and conductor \(f\). Let \(A\) be an irreducible quartic Weil representation with determinant \(\delta\) and conductor \(f\). For every quadratic parameter \(S\) of depth \(t>f-2\), with local correspondent \(\sigma\),
\[
\gamma(s,\Pi\times\sigma,\psi)
=\gamma(s,S,\psi)^3\gamma(s,\delta S,\psi)
=\gamma(s,A\otimes S,\psi).
\]
Thus only quadratic depths at most \(f-2\) require a separate comparison.
\end{lemma}
\begin{proof}
Use the additive character of conductor ideal \(\OO_F\) of
Proposition~\ref{calcs:A3.4}. Put \(D=(f-4)/4\).
The determinant \(\delta\) has Swan at most \(D\) by the
single depth of \(A\). In particular \(D<t/2\). Thus the strict
half-range calculation in the proof of
Lemma~\ref{lem:loc-signed-descent}, applied to \(A-3\mathbf1-\delta\) against \(S\), gives the asserted
arithmetic product. It remains to compare \(\Pi\) with \(A\).
For this comparison normalize the sources and tests to be unitary
by unramified absolute-value twists. These translate \(s\) on both
sides. We keep the same letters for the normalized data.

\proofstep{1}{The common level}
Put \(B=1\boxplus1\boxplus1\boxplus\delta\), irreducible generic
in this normalization. The mirabolic construction of
Proposition~\ref{calcs:A3.4} starts at \(c=a(\delta)\) and costs
at most three further levels if \(c>0\), four if \(c=0\).
Since \(c\le1+\lfloor D\rfloor\) and \(f\ge4\), the resulting
level is at most \(f\). The two vectors for \(B,\Pi\) agree on the
mirabolic and transform on \(K_4(f)\) by \(\delta\) of the
lower-right unit.

For every generic rank-two auxiliary \(\tau\) with \(a(\tau)\le f\)
and centre \(\delta\), the breaks of its Weil part \(T_\tau\)
are at most \((f-2)/2<t/2\). For a wild supercuspidal use
\(a(\tau)=2+2\operatorname{depth}(\tau)\). Unequal principal
series heights leave the larger positive height in the product,
hence at most \(D\). Equal positive heights \(u\) give conductor
\(2+2u\). For a wild Steinberg twist the character and its square
have equal height in odd residue characteristic. Thus
\(T_\tau-1-\delta\) against \(S\) gives one by the same half-range
formula. There are no Euler or monodromy corrections since tensoring
with \(S\) leaves no inertia invariants. By Lemma~\ref{lem:two-dihedral}
for quadratic supercuspidals and multiplicativity for the other
tests, the common factor is
\(\gamma(s,S,\psi)\gamma(s,\delta S,\psi)\)
with exponent \(4(1+t)\).

\proofstep{2}{The auxiliary character}
Take a unitary \(\lambda\) of conductor \(L>\max(2f,2t+2)\).
In particular \(L>a(\det S)\). The auxiliary factors of
\(\tau\lambda\) likewise depend only on \(\delta\), since
\((f-2)/2<(L-1)/2\). Use the rank-three comparison in
Proposition~\ref{calcs:A3.4} with \(K_2(f)\), common level \(f\)
and \(\kappa=L+2(1+t)\). The two Fourier support bounds are
at least \(\kappa-f\ge f\), and the lower-row bound
\(\kappa-L=2(1+t)>f\) follows from \(t>f-2\).
Thus \(\Pi\) and \(B\) give equal factors against
\(\sigma\boxplus\lambda\).

To cancel \(\lambda\) directly, use for each source a matrix
coefficient equal to one on \(1+\pp_F^f M_4(\OO_F)\), obtained
by averaging the dual functional there. Put
\(b=\lceil L/2\rceil\) and take \(v_F(c_\lambda)=-L\) with
\(\lambda(1+y)=\psi(c_\lambda y)\) on \(\pp_F^b\).
Use the Godement--Jacquet test function
\[
 \Phi(1+X)=\psi(-c_\lambda\tr X),\qquad
 X\in\pp_F^b M_4(\OO_F),
\]
extended by zero. Since \(2b\ge L\), the determinant twist
cancels it on this coset. The dual support is
\[
 c_\lambda I+\pp_F^{-b}M_4(\OO_F)
     =c_\lambda(1+\pp_F^{L-b}M_4(\OO_F)).
\]
Both \(b,L-b\) are at least \(f\), so on the dual support the
inverted matrix coefficients have the common value
\(\delta(c_\lambda)^{-1}\). The original integrals are equal
and nonzero and the dual integrals agree, giving the same
standard gamma factor for \(\lambda\). Multiplicativity now
cancels this factor and gives the comparison against \(\sigma\).
Undo the unramified shifts in the comparison with \(A\) and
use the arithmetic product for the original data. The Euler
factors are one and the determinants give additive covariance.
\end{proof}

\begin{proposition}[Regular unramified quartics of Swan conductor four]\label{calcs:B1.3}\label{calc:308f}
In odd residue characteristic, regular unramified quartic types of Swan conductor four correspond bijectively to their Weil inductions, with matching determinant and every scalar and quadratic factor. The arithmetic inducing character is the compact field character multiplied by \((-1)^{v_L}\). The bijection is taken modulo Frobenius conjugacy and extends to the common scalar orbits.
\end{proposition}
\begin{proof}
Let \(F\) have odd residue characteristic and let \(L/F\) be unramified quartic, let \(\psi\) have conductor ideal \(\pp_F\), and let \(\beta=u/\varpi\) with \(\bar u\) of degree four. On \(J=L^\times K_4^1\), where \(K_n^i=1+\pp^iM_n(\OO_F)\) in an integral basis of \(L\), take the character \(\Lambda\) with \(\Lambda(1+Y)=\psi(\tr(\beta Y))\). Put
\begin{equation*}
\fitmath{.987\linewidth}{\Pi=\mathrm{c\! -\! Ind}_J^{\GL_4(F)}\Lambda,
 \qquad \xi(x)=(-1)^{v_L(x)}\Lambda(x),\qquad
 V=\Ind_{L/F}\xi,\qquad \omega=\det V=\omega_\Pi.}
\end{equation*}
In odd residue characteristic the full local scalar and quadratic gamma factors of \(\Pi\) agree with those of \(V\). In particular for every depth-zero quadratic supercuspidal \(\tau\) the explicit centred answer is
\begin{equation}\label{eq:calculation-18}
\fitmath{.86\linewidth}{w(\Pi\times\tau)=w(\Pi)^2\omega_\tau(N_{L/F}\beta)^{-1} .}
\end{equation}
The proof uses the common integral polynomial charts in the calculations in the proof of Lemma~\ref{calcs:C1.1} and the proof of Proposition~\ref{calcs:C1.2}. The residue-two simplifications in their terminal formulas change at three depths. The following calculations retain the terms needed in odd residue characteristic. Write \(T\) for the parameter of \(\tau\), \(s_j=e_j(\beta)\) for the elementary symmetric functions of its four conjugates, and \(S=s_1\). Twists by unramified absolute-value characters may be removed in computing centred roots. For the lower-rank compact character and its inducing character use the explicitly matched degree-two correspondence, including the tame rectifier on a ramified inducing field and the unramified quadratic rectifier on an unramified inducing field. See \cite[\S\S19, 34.4]{BHGL2} and \cite[Theorem~2.7]{JPSS}.

\proofstep{1}{Scalar tests}\hypertarget{proofstep:332328}{} 

For a scalar \(\mu\) of height at most one choose its coefficient \(c\in\pp^{-1}\) on \(U_F^1\). On \(K_4^1\) the twisted type has trace character of \(\beta+c\), whose residue after scaling remains regular. The Godement--Jacquet test supported on \(K_4^1\) with inverse trace character has Fourier support \((\beta+c)K_4^1\). Its central value is
\begin{equation*}
\fitmath{.987\linewidth}{w_F(\Pi\mu)=\Lambda((\beta+c)^{-1})\mu(N(\beta+c))^{-1}\psi(\Tr_{L/F}(\beta+c)).}
\end{equation*}
The Tate test over \(L\) gives the same expression with \(\xi\). The unramified quartic induction constant and the extra unramified character at the endpoint each contribute \(-1\).

For \(h=\Sw\mu\ge2\) use \(j=\lfloor h/2\rfloor+1\), \(k=h+1-j\), and a coefficient \(c\) of valuation \(-h\) on \(U_F^j\). We apply the inverse trace Schwartz function on \(K_4^j\) to \(\Pi\mu\) and the spherical fourfold principal series twisted by \(\mu\). The respective Fourier supports are \((c+\beta)K_4^k\) and \(cK_4^k\). Their residual integral on \(1+Y\in K_4^k\) has the same integrand \(\psi(c\tr Y)\mu(\det(1+Y))^{-1}\), because the coefficient of \(\Lambda\) cancels the extra \(\beta Y\). The determinant and absolute-volume factors agree. The ratio to \(w_F(\mu)^4\) is
\begin{equation*}
\fitmath{.987\linewidth}{\Lambda((c+\beta)^{-1})\mu(N_{L/F}(1+\beta/c))^{-1}\psi(\Tr_{L/F}\beta).}
\end{equation*}
The same Tate calculation on \(L\) replaces \(\Lambda|_{L^\times}\) by \(\xi\). Inducing \(\mu\circ N_{L/F}\) gives four unramified twists of \(\mu\) with product of roots \((-1)^h w_F(\mu)^4\). This cancels the rectifier at the endpoint of valuation \(h\). The standard conductor is \(4(1+\max(1,h))\).

\proofstep{2}{The low polynomial chart and the tame test}\hypertarget{proofstep:334109}{} 

Let \(f(Z)=\det(Z-\beta)\), \(g(Z)=Z^2+pZ+n\), \(G=\left(\begin{smallmatrix}0&-n\\1&-p\end{smallmatrix}\right)\), \(H=g(\beta)\), \(v_1=2p+s_1\). We use the basis \(1,\beta,H,\beta H\), weighted by \(1,\varpi,\varpi^2,\varpi^3\) to give an integral basis. Its reductions in \(\bar u\) are monic of the successive degrees. The fixed last covector in the original integral forces the residual \(L^\times\)-multiplier to be one, since a nontrivial element minus one in \(k_L\) is invertible. In the resulting quotient the lower-triangular \(\GL_2\) cell has \(a,d\in1+\pp\), \(l\in\pp^2\), and the extra row has entries in \(\pp^3,\pp^2\). The direct integral is their positive volume. In the dual cell, multiplication by \(H\) translates the quadratic variable by \(U=-f(G)(1+v_1E_{12})\). Its determinant has valuation \(-8\), because after scaling the quadratic polynomial is coprime to the quartic residue polynomial. The same cell remains. The upper characters have combined exponent \(2v_1\bmod \pp\): on writing \(d'=d-lv_1\), the two first-order terms in \(lv_1^2\) have opposite signs, and the term \((v_0-pv_1)l(1-(ad)^{-1})\) has positive valuation. Here \(v_0\) is the constant coefficient of \(H\) in \(H^2=(v_0+v_1\beta)H+u_0+u_1\beta\), of valuation at least \(-2\). These are integral identities in the cited chart. The central \(-I_2\) in \(-f(G)\) cancels the functional-equation sign \(\omega_\tau(-1)^3\). In particular one obtains
\begin{equation}\label{eq:calculation-19}
\fitmath{.86\linewidth}{w(\Pi\times\tau)=\Lambda(H^{-1})\lambda_\tau(f(G)^{-1})\psi(2v_1),}
\end{equation}
where the test character has the opposite trace coefficient \(-G\). For the depth-zero test \(g=Z^2\), take a finite cuspidal Whittaker vector fixed by \(K_2^1\). Its top block has zero trace on the indicated lower cell. The nilpotent \(G\) gives \(H=\beta^2\) and \(f(G)=N\beta(1+bG)\) with \(b=f_1/f_0=-\Tr_{L/F}(\beta^{-1})\in\pp\). The latter principal unipotent acts trivially. Equation \eqref{eq:calculation-19} becomes \eqref{eq:calculation-18}, since \(w(\Pi)=\Lambda(\beta^{-1})\psi(S)\). Arithmetically \(T|_{W_L}\) splits into tame lines. Their two Tate factors against \(\xi\) contribute exactly their product at \(\beta^{-1}\), namely \(\omega_\tau(N\beta)^{-1}\), relative to \(w_F(V)^2\).

\proofstep{3}{Swan-one and Swan-two quadratic tests}\hypertarget{proofstep:336535}{} 

For \(t=1/2\) write \(T=\Ind_{E/F}\theta\) with \(E/F\) ramified quadratic and \(\theta\) of height one. In odd residue characteristic its tame rectifier is trivial on principal units. Choose the leading coefficient \(z\in E\) on \(U_E^1\) trace-zero, \(v_E(z)=-1\). Such a choice follows by replacing any coefficient by its anti-invariant part, since its trace is integral. The test type has the same ordinary coefficient and the opposite sign convention gives \(G^2=z^2 I\). In \eqref{eq:calculation-19} take \(g(Z)=Z^2-z^2\). Then
\begin{equation*}
\fitmath{.987\linewidth}{\Lambda(H^{-1})=\Lambda(\beta^{-1})^2\psi(z^2\Tr_{L/F}\beta^{-1}).}
\end{equation*}
Write \(f(G)=A(1+bG)\). Then \(A/N\beta\in U_F^1\) and \(b\equiv f_1/f_0=-\Tr\beta^{-1}\pmod{\pp^2}\), by separating the even and odd coefficients and using \(v_F(z^2)=-1\). The centre of \(\tau\) is tame. The inverse test character at \(1+bG\) contributes \(\psi(2bz^2)\), by its ordinary trace law with coefficient \(-G\). Therefore the common answer is
\begin{equation}\label{eq:calculation-20}
\fitmath{.86\linewidth}{w(\Pi)^2\omega_\tau(N\beta)^{-1}\psi(-z^2\Tr_{L/F}\beta^{-1}).}
\end{equation}
For the arithmetic verification put \(D=EL\). The pullback of \(\xi\) to \(D\) has quadratic-logarithm coefficient \(\beta\) on \(U_D^1\). Indeed \(\Tr_{D/L}x\in\pp_L\) there and \(N_{D/L}(1+x)=1+\Tr x+Nx\). The difference between its logarithm and \(\Tr(x-x^2/2)\) is \(\tfrac12(\Tr x)^2\), invisible to \(\beta\). For a height-two character of log coefficient \(c\), twist by a character of height one with coefficient \(z\). The unit Gauss integral localizes to \(U^1\) upon integrating over \(U^2\), and completing the square in \(cx^2/2-zx\) gives the quotient \(\theta_D(c)^{-1}\psi_D(-z^2/(2c))\). Here \(c=\beta\). The induction constants cancel relative to \(V\otimes\Ind_{E/F}1=V\oplus V\omega_{E/F}\). At the central endpoint \(\theta_D(\beta)=\theta(N_{L/F}\beta)\), and \(\theta|_{F^\times}\omega_{E/F}=\omega_\tau\). The additive term is \(\psi_F(-z^2\Tr_{L/F}\beta^{-1})\), proving \eqref{eq:calculation-20}.

For a scalar-minimal test of depth one, its inducing field \(E/F\) is unramified quadratic. Take \(G=M_B\) for the negative of an ordinary coefficient \(B=-b\), with quadratic polynomial \(g\), and let \(\zeta\) be the inducing character. On \(W_L\) the test is the sum of the two lifts of \(\zeta,\zeta^\sigma\). The linearizing coefficients of their products with \(\xi\) are \(\beta-B,\beta-B^\sigma\), both of valuation \(-1\). Their product is \(H\); the corresponding two norm endpoints on \(E\) multiply to \(f(B)\), by the four factors in the characteristic polynomial. The two quartic rectifiers and the two unramified quartic induction constants cancel in pairs. The unramified quadratic rectifier is trivial at \(f(B)\) of valuation \(-4\). The additive factor is \(\psi(2\Tr\beta-4\Tr_{E/F}B)=\psi(2v_1)\). Thus the product of the two Tate sums is \eqref{eq:calculation-19}. For a scalar-nonminimal test of depth one move its scalar to the source, where \(\beta\mapsto\beta+c\) preserves the regular top residue and multiplies \(\xi\) by the norm lift. The test drops to one of the first two cases.

\proofstep{4}{The two intermediate depths}\hypertarget{proofstep:339973}{} 

For \(t=3/2,2\) compare to the principal-series factor \(w(T)^3 w(\omega T)\). Here are the compact quantities from the weighted chart. Let \(b\) be the actual positive quadratic ordinary frequency, \(X=-\varpi^2 b\), \(Z^2+pZ+n\) its quadratic polynomial (for a scalar-leading test with lower compact coefficient, use the translated companion specified below). Set
\begin{equation*}
\fitmath{.987\linewidth}{U=\varpi^2p/n=\Tr_{E/F} b^{-1},\qquad
  D=\varpi^4/n=N_{E/F} b^{-1}.}
\end{equation*}
At depth \(3/2\) the field is ramified, \(v(p)\ge1,v(n)=1,v(U)\ge2,v(D)=3\). At depth two \(n\) is a unit, \(v(U)\ge2,v(D)=4\). The compact relative phase in the weighted chart is
\begin{equation}\label{eq:calculation-21}
\fitmath{.86\linewidth}{\psi\bigl(s_2 U+D(s_1s_2-s_3)\bigr).}
\end{equation}
We verify this phase using one polynomial for both projections.
Put \(y=\varpi^2\) and \(d_0=\varpi,1\) at \(t=3/2,2\), respectively.
In the basis \(1,Z,g(Z)/d_0,Zg(Z)/d_0\) let \(A_*\) be
multiplication by \(Z\) modulo \(\Phi_*=Z^4-yS Z^3\).
For the reference put \(\omega\) first in the principal series.
The open Borel section of right character \(\omega(k_{44})\)
on \(K_4^1\) exists since \(\omega\) kills \(U_F^2\), and its
Jacquet integral at one is nonzero by integration over \(N_4\cap K_4^1\).

Use steps~(6), (8)--(9) of Proposition~\ref{calcs:C1.2} with
\(\psi(y^{-1}\cdot)\) and middle simple entry weighted by \(d_0\).
At integral depth put \(\mathcal V_i=K_i^1\) and project on
\((N_i\cap K_i^1)K_i^2\). At half-integral depth project on
\(\mathcal V_i=1+\frP_i^2\) for alternating weights \(0,1\).
The normalized raw quartic functions agree on all of \(\mathcal V_4\).
Indeed, pass to powers and factor as upper unipotent times lower triangular.
In unscaled powers of \(\beta\) the lower factor has diagonal in \(U_F^1\)
and strict lower bounds \(1+2(i-j)\) at integral depth.
At half-integral depth the bounds in positions \(21,32,43,31,42,41\)
are \(3,3,3,4,4,6\). This gives physical first congruence,
and pairing with \((-s_4,s_3,-s_2,S)^t\) leaves only \(S\)
times the last diagonal increment, precisely the reference phase.
The upper characters agree. Thus both projections for \(A_*\)
retain value one, using \(\tr(\frP^5)\subset\pp^3\) in the ramified chart.

Use \(A_*\) throughout the support calculation. Put
\(R=g(A_*)/d_0,\ C=-\Phi_*(G)/d_0^2\), \(G=M_X\).
Both preserve the corresponding lattice or chain. Indeed
\(A_*^2,pA_*\in d_0\frP^0\) in the ramified chart,
\(\det R=(n/d_0)^3g(yS)/d_0\) is a unit and \(C\) is
multiplication by a unit. Polynomial division gives
\(P_0(C^{-1})R\in N_4\) with the upper shear in its last block.
After the common column cut, write the dual variable as
\(C^{-1}k\), \(k\in\mathcal V_2\). For projector variable \(v\)
the raw argument is
\[
 (P_0(C^{-1})R)\bigl(R^{-1}\diag(k,I_2)vR\bigr)R^{-1}.
\]
The bracket belongs to \(\mathcal V_4\), including the full middle digit.
Thus only the right action of \(R^{-1}\) before averaging remains
in the quotient. The test vector, measures and central correction agree.
In unscaled powers \(R\) divided by \(n/d_0\) is
\(1+U J_*+D J_*^2\) with \(J_*e_i=e_{i+1}\) for \(i<4\),
\(J_*e_4=S e_4\). This lies in the physical first congruence group.
The last diagonal change \(US+DS^2\) gives the same character.
The entries \(43,42\) are \(U+DS,D\), so the remaining inverse
trace is \(s_2(U+DS)-s_3D\), proving \eqref{eq:calculation-21}.
At integral depth a scalar-leading test uses \(X=x_F+\varpi^{2-s}X_0\) from its scalar and lower-depth quadratic type, \(s=\lceil d(\tau_0)\rceil\). The basis change from the physical field basis is upper triangular with entries \(1,x_F,0,\varpi^{2-s}\), as in step~\hyperlink{proofstep:2699839}{(8)} of the proof of Proposition~\ref{calcs:C1.2}. This retains the same projected ordinary character, including the scalar determinant law.

At \(t=2\) the term with \(D\) is trivial so \eqref{eq:calculation-21} is \(\psi(s_2 U)\). Write \(T=\Ind_{E/F}\theta\) using the tame inducing field, \(d=e(E/F)\in\{1,2\}\). The character \(\theta\) has Swan \(2d\) over \(E\). Take \(c\) of valuation \(-2d\) with \(\theta(1+x)=\psi_E(c(x-x^2/2))\) on \(\pp_E^d\). The truncated logarithm is additive through grade \(2d\), since \(3d\ge2d+1\). Each unramified factor of \(L\otimes E\) contributes a low character with ordinary coefficient the appropriate conjugate of \(\beta\) on \(U^d\), by norm linearization. The central character has coefficient \(S\). The Gauss integral localizes to \(U^d\) upon integrating \(U^{d+1}\), so each low twist of coefficient \(z\) contributes its inverse endpoint value at \(c\) and \(\psi(-z^2/(2c))\). The product of the character endpoints differs from the determinant endpoint only by the unramified determinant of the permutation module, which is trivial at \(v_E(c)=-2d\). The same sign in the base value of the unramified permutation twists is trivial. Therefore the net phase after division by the principal-series comparator is
\begin{equation*}
\fitmath{.987\linewidth}{\psi_E\big((S^2-\Tr_{L\otimes E/E}\beta^2)/(2c)\big)
 =\psi_E(s_2/c).}
\end{equation*}
This is \eqref{eq:calculation-21}: \(c\) and the physical quadratic coefficient \(b\) have the same top digit by their ordinary trace laws and the tame rectifier. In a scalar-leading test of underlying tame type this digit is the leading ground scalar. Replacing one lift by the other in \(s_2/c\) changes it by an element of \(\pp_E\). In particular the scalar-leading phase in odd characteristic need not be one.

At \(t=3/2\) the test has tame ramified inducing field \(E\), with inducing character of Swan three. The true inducing character and the extended type agree on \(U_E^1\), since the rectifier is tame. Choose \(b\) as their common linearizing coefficient on \(U_E^2\). Write \(x=b^{-1}\). The scalar calculation against a ground character \(\eta\) of height at most one, with coefficient \(c\) on \(U_F^1\), gives
\begin{equation*}
\fitmath{.987\linewidth}{\frac{w(T\eta)}{w(T)}=\eta((Nb)^{-1})\theta(1+cx)^{-1}
                 \eta(N(1+cx))^{-1}\psi_F(2c).}
\end{equation*}
Indeed the two inducing Tate sums have single ordinary shells at \(b+c,b\) on \(U_E^2\), using \(v_E(b)=-3\); their lambda constants cancel. The same identity holds after unramified extension with the norm-lifted inducing character and the same \(b\). Apply it over \(L\) with \(c=\beta\) and over \(F\) with \(c=s_1\). Unramified induction expresses the desired quartic/principal-series quotient as the quotient of those two scalar variations, since the unramified sign in \(\omega\) cancels the product of the four unramified twists of \(T\). The endpoints at \(Nb\) and the additive phases cancel. If \(c_i\) are the four conjugates of \(\beta\), the remaining inverse inducing-character endpoint is
\begin{equation*}
\fitmath{.987\linewidth}{\frac{\prod_i(1+c_i x)}{1+s_1x}
 \equiv 1+s_2x^2+(s_3-s_1s_2)x^3\pmod {\pp_E^4}.}
\end{equation*}
Its inverse ordinary character has phase \(\psi(-s_2 U+2D(s_3-s_1s_2))\), since \(\Tr(x^2)=U^2-2D\) and \(U^2\) is negligible. The scalar norm-character endpoint has phase \(\psi(2U s_2+3D(s_1s_2-s_3))\), by \(N(1+cx)=1+Uc+Dc^2\) and the second and third power-sum identities. Their product is \eqref{eq:calculation-21}, including in residue characteristic three.

\proofstep{5}{Strictly higher tests}\hypertarget{proofstep:346649}{} 

For \(t>2\), the Proposition~\ref{calcs:A3.5} principal-congruence proof applies with \(K_n^2\) and an additive character \(\psi_2(y)=\psi(\varpi^{-1}y)\) of conductor ideal \(\pp^2\). Here are the changes needed for this stronger level. Over \(R=\OO_F/\pp^2\) the mirabolic module \(\Ind_{N_m(R)}^{P_m(R)}\vartheta\) for the primitive additive character is irreducible. The last-column weight orbit now consists of the primitive covectors over \(R\); their stabilizer is the smaller mirabolic and they form one orbit by elementary row reduction. Induction in stages gives the same irreducibility and the same multiplicity-one test: all simple-root coefficients must be units of \(R\). Thus two \(K_4^2\)-fixed vectors with nonzero primitive Whittaker functional yield common normalized mirabolic vectors, by the projection and Iwasawa argument of Proposition~\ref{calcs:A3.5}. For the source use the companion basis of \(\alpha=\varpi\beta\). The regular unipotent intersection \(N_4\cap J=N_4\cap K_4^1\) has the given primitive additive character, since a field multiplier that is upper unipotent on the residue space is one, and the subdiagonal of \(M_\alpha\) consists of ones. The compact-induced Whittaker function on \(N_4J\) with its left generic and right type laws supplies the required value one and is fixed by \(K_4^2\). For the principal-series comparator \(1\boxplus1\boxplus1\boxplus\omega\) the open Borel cell \(B_4w_4K_4^2\) supplies the nonzero value, since \(\omega|_{U_F^2}=1\).

In the adjacent-rank proof adjoin a highly ramified character \(\lambda\) of conductor \(M\) to \(\tau\). Each contributing generic rank-two auxiliary test has
\(K_2^2\)-invariants. Its Weil part has breaks at most one.
Indeed choose in the invariant space an eigenvector under
\(\diag(\OO_F^\times,1)\) and twist away its eigencharacter
by a determinant twist of conductor at most two. Translating
the twisted vector by \(\diag(\varpi^{-2},1)\) gives a
newform-subgroup invariant at level four. Conjugation back
takes the two off-diagonal entries into \(\pp^2\), the
last diagonal entry into \(U_F^4\), and the first into
\(\OO_F^\times\). Thus the twisted conductor is at most
four. For a supercuspidal this bounds the depth by one.
For a principal series restrict to \(\GL_2(\OO_F)\).
At a nonzero value of a \(K_2^2\)-fixed section, normality
forces both inducing characters to be trivial on \(U_F^2\).
For a special representation the same assertion follows by
exactness of compact invariants in its inducing series.
Undoing the twist preserves the break bound. The auxiliary factors against \(T\) and \(\lambda\) are the already locally matched lower-rank factors in odd residue characteristic. Apply \cite[4.6]{DeligneHenniart} to their tame-or-level-one virtual difference from \(1+\det\), using \(t>2\). Use \(\psi_2^{-1}\) for the inner gamma factors and the following standard ratios. For any character \(\eta\) trivial on \(U_F^2\), each standard ratio \(w(D\eta)/w(D)\), \(D=T,\lambda\), is multiplicative in \(\eta\) by applying the same theorem to \(\eta+\eta'-1-\eta\eta'\). It is the evaluation of \(\eta\) at a class in \(F^\times/U_F^2\), of valuation \(a(D)-2\dim D\) by unramified twisting. Thus the auxiliary rank-three gamma factor against any surviving rank-two test is \(C\omega_{\rm test}(Y)^{-1}q^{-2\kappa s}\), \(v(Y)=-\kappa\), \(\kappa=2(t-1)+M-2\). As in Proposition~\ref{calcs:A3.5} use the shell \(Y K_2^2\), row cutoff \(x\in Y\pp^2,\ y\in Y U_F^2\) and outer unit cutoff \(U_F^2\). The central evaluation on the shell exactly cancels the test dependence. The Fourier row cutoff has both coordinates in \(Y^{-1}\OO_F\) and the outer cutoff gives \(v(u)\ge2-M\). Consequently \(v(u/y)\ge2(t-1)\ge2\), \(v(x/y)\ge2\), and \(v(y^{-1})\ge2\). The two functional-equation integrals agree with the reference as in Proposition~\ref{calcs:A3.5}, including the common nonzero second integral. Cancel \(\lambda\) by local highly ramified scalar stability. Returning from \(\psi_2\) to \(\psi\) in the outer comparison gives identical multipliers by equality of ranks and central characters. This gives the principal-series value \(w(T)^3w(\omega T)\); arithmetically the same strict bound \(t>2\) applies to \(V-3-\omega\).

The quartic and quadratic have no common inverse wild top constituent at \(t=1\), since the quartic top orbit has degree four. Otherwise the larger slope is the unique tensor slope. The arithmetic conductor is thus \(8(1+\max(1,t))\). The comparisons include every unramified translate of the
quadratic test. Retaining its uniformizer value thus gives
the same exponent on the compact side. Both dual Euler factors and both original Euler factors are one, by unequal supercuspidal rank on the compact side and the nonzero tensor break on the Weil side. Additive scaling agrees via the common determinant.

Given a height-one character \(\xi\) of \(L^\times\) with regular leading residue, its character on \(U_L^1\) determines \(\varpi\beta\bmod\pp_L\) by the perfect residue trace pairing. Prescribe \(\Lambda|_{L^\times}=(-1)^{v_L}\xi\) and its matrix trace character on \(K_4^1\). These prescriptions agree on \(U_L^1\) and the field subgroup stabilizes the matrix character, so they form the required character of \(J\). Changing the lift of \(\beta\) leaves this character unchanged. Galois conjugation of the data changes the integral realization by conjugacy. Thus the signed comparison uses the same explicit inverse on this family as the dyadic source construction. Simultaneous scalar translates preserve all of the factor identities.

\proofstep{6}{Inverse for regular unramified quartic labels}\hypertarget{proofstep:351334}{}  Fix an unramified quartic field in an integral basis and lift the regular first-unit frequency by a Teichm\"uller representative. A character on its multiplicative group with this first-unit frequency extends uniquely to the stated character of J by the trace law on the first matrix congruence group: the prescriptions agree on the intersection and the field units preserve the trace character. Conversely restriction to the field and multiplication by the same unramified quadratic rectifier recover the Weil label. Both prescriptions commute with Frobenius and any change of the integral embedding.

For clarity, any intertwiner between the compact types already lies in the product of the centre and the maximal compact subgroup. Write its Cartan decomposition and absorb the integral changes of basis. If the diagonal exponents are not all the same, the elements 1+\(\pi \)xE\_ij, for a\_j>a\_i, become second congruence elements after conjugation by the inverse diagonal. Intertwining would force the residue coefficient u\_ji to vanish for every such pair. This gives a proper invariant subspace for the regular elliptic residue frequency, a contradiction. In the maximal compact the intertwiner must conjugate the two frequencies on the residue space. After a common integral choice of the quartic embedding and a residue Frobenius, its residue lies in the quartic multiplicative centralizer, so it belongs to J. Mackey's intertwining criterion now identifies precisely the Frobenius orbits of these compact labels. The Weil inductions also identify precisely those orbits, since the first-unit character has degree four under Frobenius. This proves the two-sided correspondence on the first positive level with regular quartic frequency, including all nonzero tame and uniformizer labels. Common scalar translates follow by twisting the constructions and the signed factors.
\end{proof}

\begin{lemma}[Unequal-depth tests of regular unramified quartics]\label{calcs:B1.4}
Let \(V=\Ind_{L/F}\xi\) be a regular unramified quartic parameter of positive integral depth \(m\), with its compact partner. For a quadratic test of full depth \(t\ne m\), the arithmetic factor and compact factor have the same scalar endpoints and normalized residual phase. This comparison holds for both depth parities and in both residue characteristics.
\end{lemma}
\begin{proof}
For a generic test supported on two characters apply the
standard comparison separately at their two depths and use
multiplicativity. This also handles the special representation,
since no scalar twist of the quartic has inertia invariants.
We now take an irreducible quadratic parameter.
There is one arithmetic proof for the two depth parities in
Propositions~\ref{calc:308g} and~\ref{calc:308h} and the
dyadic regular quartic. We use the notation \(\alpha,X,f,g,\phi_\ell\) of Proposition~\ref{calcs:B1.6}, actual tensor input \(T\), field label \(\xi\) on \(L\), and write \(V=\Ind_{L/F}\xi\). Take \(m>0\) and a test of full depth \(t\ne m\). Write \(\lambda_\tau\) for the true quadratic type scalar on ground times principal units, including the central action. In case of a positive dominating scalar, add its coefficient and twist the scalar by the norm character. Then
\begin{equation*}
\fitmath{.987\linewidth}{\begin{aligned}
 t<m:\quad \frac{w_m(VT)}{w_m(V)^2}
  &=\phi_m(-4\Tr X)\,
      \xi(g(\alpha)/\alpha^2)^{-1}\lambda_\tau(f(X))^{-1},\\
 t>m:\quad \frac{w_\ell(VT)}{w_\ell(T)^4}
  &=\phi_\ell(2\Tr\alpha)\,
       (-1)^{\Sw T}\xi(g(\alpha))^{-1}
                        \lambda_\tau(f(X)/X^4)^{-1}.
\end{aligned}}
\end{equation*}
The traces are from the quadratic and quartic fields respectively. No rank-four lift is involved.

Indeed \(w_\ell(VT)=w_{\ell,L}(T_L\xi)\) by induction since the induction constant is squared. Also \(w_m(V)^2=w_{m,L}(\xi)^2\). We give the shell comparison over \(L\) explicitly, since the
dominant coefficient can include a scalar translation.

For an unramified quadratic minimum, restriction to \(W_L\)
gives two characters. Use the two Tate integrals, with the
two conjugate coefficients \(-X_i\) and the norm lifts of the
inducing label. This includes the tame minimum. For a ramified
quadratic minimum use the rank-two standard integral over \(L\)
on the period-two chain of the minimum. In odd residue
characteristic the inducing character pulls back by norm
under unramified restriction, by Mackey and reciprocity.
The rank-two corrections over both fields are tame, so the
compact principal character pulls back by the same norm.
Trace surjectivity on the successive grades preserves the
ordinary coefficient. In the dyadic case
Proposition~\ref{prop:tamelabel} gives the same ordinary coefficient
and the norm action on principal field units, also for a
primitive parameter. These are statements about the type in
rank two. No separability of its coefficient field is needed in
the matrix integral. A scalar translation of the minimum adds
the scalar coefficient and multiplies the field label by the
norm character. In particular the centre over \(L\) is
\(\omega_\tau\circ N_{L/F}\).

Put \(D=\max(m,t)\), and use \(e=1\) for the two separate
characters and \(e=2\) on the ramified chain. Take initial and
residual grades
\[
 b=\lfloor eD/2\rfloor+1,\qquad k=\lceil eD/2\rceil .
\]
At scale \(\phi_{\ell,L}\) the dominant coefficient \(B\) is
\(\alpha\) or \(-X\), respectively for \(m>t\) or \(t>m\).
In the split case use the corresponding component throughout.
The shift of \(B\) is \(e(\ell-D)\), including when a scalar
dominates the minimum. The lower coefficient \(C\) has larger
shift. The initial inverse-character tests have dual shells
\((B+C)U^k\) and \(BU^k\), since the dual lattice has grade
\(e\ell+1-b=e(\ell-D)+k\). Here \(U^i\) denotes the
corresponding chain or field group. The ordinary laws hold
on the initial group since \(2b>eD\). On the whole residual
group the lower action is ordinary since \(2k>e\min(m,t)\).
For a determinant twist of height \(h\) in either use, the
trace on grade \(i\) has order at least \(\lceil i/e\rceil\)
and the nonlinear determinant term has order at least
\(\lceil 2i/e\rceil>h\). This explains why the original
chain works after adding a scalar.

Writing the residual variable as \(1+Y\), the extra Fourier
phase at \(CY\) cancels the lower action. The dominant
residual integrand is unchanged, even if it is nonlinear.
For \(m>t\) the reference is the scalar character in each
of the two slots, realized in rank two by the spherical
principal series twisted by \(\xi\). Its spherical vector
before twisting is fixed by the chain units. For \(t>m\)
the two endpoints differ by a principal field unit, acting
scalarly on the type vector. Thus the remaining terms are the
constant phase at \(C\) and the inverse endpoint values, with
the same determinant powers and volumes. Direct tests have
nonzero equal volume by normalization at one.

For \(m>t\) the centre at \(\alpha\) contributes the inverse of
\(\omega_\tau(N_{L/F}\alpha)\). The relative principal argument
\(1-X/\alpha\) has norms \(f(X)/N_{L/F}\alpha\) toward the
test field and \(g(\alpha)/\alpha^2\) toward \(L\). This
gives the first line, since the test centre and principal
values combine to \(\lambda_\tau(f(X))\). For \(t>m\)
the corresponding arguments are \(f(X)/X^4\) and
\(g(\alpha)\). The constant traces are \(-4\Tr X\) and
\(2\Tr\alpha\), respectively. Finally
\(w_{\ell,L}(T_L)/w_\ell(T)^4\) is the product of the four
unramified twist variations divided by the squared induction
constant. It is \((-1)^{\Sw T}\), since the additive shift
changes the exponent by a multiple of two.

For \(t<m\) the quartic argument in the ratio is principal. For \(t>m\), \(g(\alpha)\) is a ground unit times a principal unit at integral \(t\), and \(\pi\) times such a unit at half-integral \(t\) since then \(v_F(n)=1,\ v_F(p)\ge1,\ \alpha\in\pi\OO_L\) for \(g(Z)=Z^2+pZ+n\). The unramified sign in \(\xi\) cancels precisely \((-1)^{\Sw T}\). The quadratic residue character correction in \eqref{eq:calculation-25} is one on the ground residue by degree four. These are exactly the compact scalar endpoints. At odd \(m\) the single-coset standard at \(\alpha\) recovers \eqref{eq:calculation-22}. The form in ratios also covers an even \(m\) when the full quartic endpoint by itself need not act by a scalar.
\end{proof}

\begin{lemma}[Tame conjugacy and nonmatching conductors]\label{calcs:B1.5}
Let \(K/F\) be a tame quartic field, of ramification index \(e\), and let \(v_K(\beta)=-m\), with \(m>0\) and \((m,e)=1\). Suppose the leading residue of \(\varpi^m\beta^e\) generates the residue field of \(K\). Successive conjugation identifies the ordinary coefficient up to the field action and conjugacy. For a supercuspidal quadratic test with disjoint leading data or unequal depth, the compact and arithmetic conductors are \(8(1+\max(m/e,t))\), where \(t\) is the test depth.
\end{lemma}
\begin{proof}
In Propositions~\ref{calc:308g}--\ref{calc:308j} the regular-field conjugacy argument can be made once. Write \(K_0\) for the maximal unramified subfield of \(K\), \(f=[K_0:F]\), \(e=[K:K_0]\), \(v_K\beta=-m\), \((m,e)=1\). The hypothesis is that \(\overline{\pi^m\beta^e}\) generates the residue field over \(k\). In particular this includes \(f=1\). Write \(\rho^e=\pi c\) for a uniformizer with \(c\) a Teichm\"uller unit in \(K_0\), by divisibility of the principal units by \(e\). Take the leading monomial \(\beta_0=c'\rho^{-m}\), \(c'\) Teichm\"uller. It generates \(K\) by the valuation and residue hypotheses. Its adjoint action preserves every ideal-chain grade and has order dividing \(e(q^f-1)\), prime to the residue characteristic. Averaging gives a projection onto \(K\) preserving every grade. On its kernel \(1-\Ad_{\beta_0}\) has an integral inverse by the finite geometric sum with coefficients linear in the exponent. Thus the successive conjugations in Proposition~\ref{calc:308i} work in all three ramification indices. For the ordinary character at grade \(b=\lfloor m/2\rfloor+1\) start the conjugations at grade \(m+1-b\), including grade \(m/2\) when \(m\) is even. The full compact group contains this grade in the even case. Each conjugated coefficient in \(K\) still generates \(K\). Intersecting the two ordinary cosets now aligns the fields and the chains. An automorphism preserving the leading monomial acts trivially on the residue extension by regularity and on the tame uniformizer by coprimality. After alignment the comparison is on the whole compact group, so at an even grade it is the normalized Heisenberg extension that determines the field label. On the arithmetic side an unramified enlargement of \(K\) containing all conjugates separates the top frequencies by the same two tests. Norm lifting is injective on the residue additive characters by trace surjectivity. This proves the common conjugacy step using only compact intertwining and tame ramification.

For nonmatching supercuspidal tests we compute the conductor directly. Take the full JPSS functional equation with variable exponent \(s_{\rm RS}\). We use the ordinary and upper projections of step~\hyperlink{proofstep:2695435}{(6)} of the proof of Proposition~\ref{calcs:C1.2}. The unscaled direct cell has determinant valuation zero. The same is true in the dual integral in the integral unit chart: the transvection detects the determinant modulo \(\pp^k\) after using \(\Delta v\equiv e_1\) in the direct case, \(v\equiv S e_1\) in the dual. In the divided unit chart the congruences on the columns have grades \((v,u)\), \(u=\lfloor\ell/2\rfloor,\ v=\lceil\ell/2\rceil\), and the transvection uses \(\pp^{u+1}\). The form \(x_1^2-px_1x_2+nx_2^2\) is constant modulo \(\pp^v\) on such increments since \(p,n\in\pp\). In particular at \(\ell=1\) the unrestricted second digit does not weaken the determinant conclusion. The right quotient measures agree by translation by a chain unit. For a dominating source at integral depth \(D\) this gives Swan \(8D\) by undoing the additive scale. For a dominating source at \(D=\ell-1/2\) using the divided unit chart the middle rescaling removes 4 from \(8\ell\), again giving \(8D\). In the extra-row chart Proposition~\ref{calcs:B1.9}, Proposition~\ref{calcs:B1.10} instead the translating determinant has valuation \(-8D\) at the original conductor-one additive character, with dual exponent \(-s_{\rm RS}\). For a higher test all determinant and scale powers agree with the spherical comparison, so multiplicativity gives \(8t\). These calculations include disjoint equality wherever it occurs.

For the weight estimates of Lemma~\ref{calc:308l}, Proposition~\ref{calc:255fo}, Lemma~\ref{calc:255fu} the adapted polynomial basis is essential. In the divided chart over a ramified quadratic base subtracting \(0,1,0,1\) from the four physical grades leaves successive differences \(d-1,\ d-1+m-R,\ d-1\) where \(R\) is the inner depth over the base and \(d=2\ell-m\ge1\). Thus all auxiliary lower triangular entries at grade \(\ell\) reach the necessary physical grade even at \(R=m-1/2\). Over the unramified base with \(m=2b\) the limiting case \(\ell=m+1,\ \Delta=0\) has physical weights \(0,1,1,2\); entries \(21,43,41\) gain at least one, and \(32\) already has depth \(b+1\). All other lower entries reach \(b+1\) as well. At disjoint equality with ramified base the two possible residual checks reduce to the same norm: the normalized test endpoint ratio is \((1-w_0/u_0)^2\) at repeated rational square, whereas at nonscalar square it is \(N_{k_2/k}(1-w_0/u_0)\). In the first case the test correction disappears and the possible inner ramified Gauss ratio cancels the source residue character as in Lemma~\ref{calcs:B2.19}. In the second the test correction cancels the source character as in Proposition~\ref{calcs:B1.10}. At disjoint equality with unramified base the two middle sums for ramified inner field give the quadratic character of \(g(\bar s)\), canceling the inner rectifier as in Proposition~\ref{calcs:B2.18}. At unequal depths the endpoint ratios are principal and the common residual phase cancels before summing.
\end{proof}

\begin{proposition}[Regular quartic types at odd integral depth]\label{calcs:B1.6}\label{calc:308g}
Over a field of odd residue characteristic, the regular unramified quartic types of odd positive integral depth correspond bijectively, modulo Frobenius, to the Weil inductions obtained by multiplying the compact field label by \((-1)^{v_L}\). The correspondence preserves determinants and all individual scalar and quadratic factors, and extends to the common scalar orbits.
\end{proposition}
\begin{proof}
Let the residue characteristic be odd, \(L/F\) unramified quartic, \(m=2j+1\ge1\), \(b_0=j+1\), and \(\psi\) of conductor ideal \(\pp_F\). Put \(\beta=\pi^{-m}u\), with \(\bar u\) of degree four, and write \(K_i^{(n)}=1+\pi^iM_n(\OO_F)\). In an integral multiplication basis take
\begin{equation*}
\fitmath{.987\linewidth}{J=L^\times K_{b_0}^{(4)},\qquad
 \Lambda|_{L^\times}=\Xi,\qquad
 \Lambda(1+Y)=\psi(\tr(\beta Y))\quad(1+Y\in K_{b_0}^{(4)}).}
\end{equation*}
Assume agreement on the intersection. Then \(\Pi=\operatorname{c-Ind}_J^{\GL_4(F)}\Lambda\) and \(V=\Ind_{W_L}^{W_F}\xi\), \(\xi=(-1)^{v_L}\Xi\), agree in determinant and all individual signed scalar and quadratic factors. The construction is bijective on these families modulo Frobenius. Include common scalar translates. The hypothesis on the leading residue is essential in this argument.

\proofstep{1}{Rank-two labels and depth scales}\hypertarget{proofstep:364924}{}  We use the local compact construction and the already matched rank-two scalar factors as in Proposition~\ref{calc:308f}, the local JPSS functional equation and multiplicativity, and rank-one Fourier integrals. No rank-four base change is assumed. For a quadratic supercuspidal write \(T=\Ind_{W_E}^{W_F}\theta\) for its tame quadratic presentation, taking a scalar-minimal presentation first and then twisting. With \(\eta=\omega_{E/F}\), the test central character is \(\theta|_{F^\times}\eta\). Its type value \(\lambda_\tau\) agrees with \(\theta\) on principal field units, and on all field units for the scalar-minimal odd integral depth unramified type. Only these facts about rectification are needed, including the central factor on \(F^\times\). They are the odd-residue rank-two formulas used in Proposition~\ref{calcs:B1.3}. For an unramified even-depth type we only evaluate a field element acting by a scalar. All ratios may first be taken after unitary normalization.

Write \(\phi_\ell(x)=\psi(\pi^{-\ell}x)\), \(w_\ell=\varepsilon(1/2,\cdot,\phi_\ell)\), with trace pullbacks on extensions. For a scalar of height at most \(m\), take coefficient \(c\) on \(U_F^{b_0}\) for \(\psi\). The regular unit \(\pi^m(\beta+c)\) gives the single dual shell on \(K_{b_0}\) in the Godement--Jacquet calculation of Proposition~\ref{calcs:B1.3}. Over \(L\) the same shell in Tate's integral gives the same endpoint and additive character. At the \(\psi\) scale the unramified quartic induction constant and the rectifier at the endpoint are both \(-1\). For height \(h>m\) take \(b=\lfloor h/2\rfloor+1\), \(k=\lceil h/2\rceil\). The two initial groups in the comparison with the fourfold scalar principal series are \(K_b\), and the dual shells are \((c+\beta)K_k,cK_k\), taking \(c\) on \(U_F^b\). Since \(k\ge b_0\), the extra trace against \(\beta\) cancels the inverse type on the whole residual group. The identical comparison over \(L\) works since \(2k>m\). The unramified twist product relative to the fourth power and the endpoint rectifier contribute \((-1)^h\) each. This proves every scalar identity with conductor \(4(1+\max(m,h))\); the determinant is \(\Xi|_{F^\times}\) since the sign of the unramified permutation representation cancels the rectifier.

\proofstep{2}{Compact quadratic tests in odd residue characteristic}\hypertarget{proofstep:367239}{}  We apply the compact calculation of
Proposition~\ref{calcs:C1.2}, steps~\hyperlink{proofstep:2693352}{(4)},
\hyperlink{proofstep:2694316}{(5)} and~\hyperlink{proofstep:2695435}{(6)},
checking the three depth ranges in odd residue characteristic. For a test of full depth \(t\), set \(\ell=\max(m,\lceil t\rceil)\), \(\alpha=\pi^\ell\beta\), \(f(Z)=N_{L/F}(Z-\alpha)\). We use the negative scaled test coefficient \(X\) so that the ordinary field character has coefficient \(-X\) for \(\phi_{\ell,E}\); write \(g(Z)=Z^2+pZ+n=N_{E/F}(Z-X)\). For \(t\le m\) move any scalar part to the quartic, which preserves regularity. In the minimal presentation put \(s=\lceil t\rceil\), \(X=\pi^{\ell-s}X_0\), with \(X_0\) the negative coefficient at scale \(s\), an unramified integral generator or a ramified uniformizer. At depth zero take an arbitrary unramified residue generator. For a scalar-leading \(t=h>m\) instead use \(X=x_F+\pi^{h-s}X_0\), where \(s\) refers to the lower minimal type and \(x_F\) is the negative coefficient of the twisting scalar at scale \(h\). The asserted formulas are
\begin{equation}\label{eq:calculation-22}
\fitmath{.86\linewidth}{\begin{aligned}
 t\le m:\quad w_m(\Pi\times\tau)
 &=\Xi(g(\alpha))^{-1}\lambda_\tau(f(X))^{-1}
     \phi_m(2\Tr_{L/F}\alpha-4\Tr_{E/F}X),\\
 t>m:\quad \frac{w_\ell(\Pi\times\tau)}{w_\ell(\tau)^4}
 &=\Xi(g(\alpha))^{-1}\lambda_\tau(f(X)/X^4)^{-1}
     \phi_\ell(2\Tr_{L/F}\alpha).
 \end{aligned}}
\end{equation}
In the integral unit chart put \(k=\lceil\ell/2\rceil,b=\lfloor\ell/2\rfloor+1\). We use the projections to the characters of \((N\cap K_k)K_b\) of the cited support argument, with ordinary coefficients \(A=M_\alpha,-G=-M_X\) in the bases \((1,\alpha,g(\alpha),\alpha g(\alpha))\), \((1,X)\). The identity \(k+b=\ell+1\) makes the upper and ordinary laws compatible. In the division \(f=g^2+(a_0+a_1Z)g+b_0'+b_1'Z\), one has \(a_1=-\Tr\alpha-2p\). The two upper phases each give \(\phi_\ell(-a_1)\), and the minus sign in \(S=-f(G)\) cancels the JPSS central sign. The row and column comparisons only use the perfect additive pairing: the direct cell is \(N_2K_b\), the dual one \(N_2 C^{-1}K_k\) with column in \((\pp^k)^2\), \(C=S(I-a_1E_{12})\). In particular the even-depth direct-cell test \(\tr(\bar G[Y,E_{12}])=0\) for a digit with zero bottom row forces \(Y_{11}=0\) over every residue field. For \(t\le m\) coprimality gives unit determinants and \(k=b=b_0\). The weighted quadratic lower part has diagonal changes of valuation at least \(b_0\) and lower entry of valuation at least \(b_0+m-s\); this puts it in the true ordinary subgroup, including \(1+\frP_E^s\) in the ramified matrix order. For a nontrivial even-depth unramified type the needed upper character occurs by conjugating the upper digit by the diagonal digit, with pairing \((x,y)\mapsto\bar\psi(xy)\). At depth zero use the finite Whittaker line. Thus the projection retains value one. At \(t<m\) the endpoint \(f(X)/f(0)\) is principal, and at equality the type is one-dimensional. There is no middle sum and the two unit-cell volumes agree, giving the first line of \eqref{eq:calculation-22}.

For integral \(h=t>m\), compare with the spherical principal series of four trivial characters, replacing \(f\) by \(Z^4\). With \(d=h-m\), weight the monomials on the source by \(0,d,2d,3d\) relative to the integral powers of \(u\). The change to the polynomial chart is upper integral unipotent for both sources. On \(K_k\) the lower factor after weighting is in \(K_{b_0}\); on the reference use the spherical vector transported from additive conductor ideal \(\OO_F\) with successive weight \(h+1\). For the upper/lower factorization \(ul\) in monomial coordinates the raw value divided by the linear trace character has correction
\(\phi_h(-\tr(A^{\rm mon}(u-I)(l-I))).\)
Here the letter \(u\) in the factorization denotes the upper factor only. The correction is trivial for odd \(h\); for even \(h\) it depends only on the middle residue digit and the common nilpotent reduction of \(A^{\rm mon}\). In the dual integral write \(y=C^{-1}k_2\). The middle argument of the raw vector for a projection variable \(v\) is \(R^{-1}\diag(k_2,I)vR\), \(R=M_{g(\alpha)}\). The two \(R\)'s have identical reduction. By cyclicity and \([R,A]=0\), the linear terms are the common test trace and the projector trace, the latter canceled by projection. The cross term, if visible, again depends only on the common residue matrices. The reference endpoint acts trivially. On the test \(z=f(X)/X^4\) is principal and commutes with \(G\); its commutator with \(k_2\in K_k\) has trivial ordinary character since \(z k_2 z^{-1}-k_2\in\pp^{k+1}M_2\) has zero trace against \(G\), and \(2k+1>h\). The scalar-leading change from \((1,X)\) to \((1,X_0)\) uses upper translation by \(x_F\) and second weight \(h-s\). The weighted lower entries at level \(b\) have depths \(b,b+h-s\) on the diagonal and below it, sufficient for the lower type. The scalar determinant law holds since \(2b>h\). Hence projection and endpoint extraction work in this case too. The comparison is of the complete integrals with the same nonzero direct volume; the reference dual integral is nonzero by its functional equation. Subtracting the two upper-phase exponents leaves \(2\Tr\alpha\).

For \(t=a-1/2>m\), use step~\hyperlink{proofstep:2705722}{(9)}
of Proposition~\ref{calcs:C1.2} with \(\ell=a\), \(d=a-m\), \(R=M_{g(\alpha)/\pi}\), \(S=-f(G)/\pi^2\). The weights \(0,d,2d-1,3d-1\) are nondecreasing, and \(\lfloor a/2\rfloor\ge b_0\). The lower factor therefore acts by the full ordinary character. The nonlinear trace vanishes by \(A\in\frP\) and \(\tr(\frP^{2a+1})\subset\pp^{a+1}\). The row and column cuts there use the two-period lattice chain only, leaving the same direct and dual volumes as for \(Z^4\). The middle simple-root coefficient \(\pi\) cancels the denominator in \(-a_1/\pi\); hence both upper phases persist. Returning to the usual character by \(\diag(I_2,\pi I_2)\) contributes \(\omega_\Pi(\pi)^{-1}\), changing the inverse value at \(g(\alpha)/\pi\) to the one at \(g(\alpha)\). This proves \eqref{eq:calculation-22}, with no simplification of the integers 2 or 4.

\proofstep{3}{Arithmetic verification by Tate integrals}\hypertarget{proofstep:373661}{}  For \(t\le m\) and unramified \(E\), restriction to \(W_L\) gives the two norm lifts. Their products with \(\xi\) have ordinary units \(\alpha-X_i\) for the conjugates \(X_i\). On \(U_L^{b_0}\) the two dual cosets are single translates of the same subgroup since \(m+1=2b_0\). The endpoint product is \(\xi(g(\alpha))^{-1}\theta(f(X))^{-1}\), and the additive term is exactly the first phase of \eqref{eq:calculation-22}. The quartic induction constant is squared. The field endpoints agree with the type values by the unit conditions above, since \(\eta\) is unramified.

For \(t=s-1/2\le m\) put \(D=EL\), and use subscripts for norm pullbacks. On \(y\in\pp_D^m\),
\begin{equation*}
\fitmath{.987\linewidth}{\xi_D(1+y)=\phi_{m,D}(\alpha(y-y^2/2)),\qquad
 \theta_D(1+y)=\phi_{m,D}(-Xy).}
\end{equation*}
Indeed \(\Tr_{D/L}y\in\pp_L^{j+1}\), so its square is invisible. Expanding the quadratic norm gives the first equality. The second uses the unramified norm to \(E\), \(m\ge s\) and \(2m>2s-1\). Compare the Tate integrals for \(\xi_D\theta_D\) and \(\xi_D\), starting on \(U_D^{m+1}\). The additive conductor ideal of \(\phi_{m,D}\) is \(\pp_D^{2m+1}\), so the dual cosets are \((\alpha-X)U_D^m,\alpha U_D^m\). Their residual integrands agree, including the quadratic term. By induction the ratio to \(w_m(V)w_m(V\eta)\) is therefore
\(\xi_D(1-X/\alpha)^{-1}\theta(f(X))^{-1}\phi_{m,D}(-X).\)
The denominator used for comparison equals \(\Xi(\alpha)^{-2}\eta(N_{L/F}\alpha)^{-1}\phi_{m,L}(2\alpha)\). The norm of \(1-X/\alpha\) to \(L\) is \(g(\alpha)/\alpha^2\). Since \(f(0)=N_{L/F}\alpha\) and \(f(X)/f(0)\) is principal, \(\lambda_\tau(f(X))=\theta(f(X))\eta(f(0))\). This gives the first line of \eqref{eq:calculation-22}, including the ramified sign.

For any \(t>m\) let \(C=L\otimes_F E\), with componentwise Tate integrals, \(e=e(E/F)\), \(D_0=et\), \(k'=\lceil D_0/2\rceil\), \(b'=\lfloor D_0/2\rfloor+1\). The pullback \(\theta_C\) has coefficient \(-X\) for \(\phi_{\ell,C}\) on \(U_C^{b'}\). This follows by unramified norm linearization to \(E\); for a scalar-leading integral \(h\), the trace of \(\pp_E^{b'}\) is in \(\pp_F^{\lfloor h/2\rfloor+1}\) and the nonlinear norm terms have valuation \(>h\). The pullback \(\xi_C\) has coefficient \(\alpha\) on \(U_C^{k'}\), since \(2k'>em\) and \(\lceil k'/e\rceil\ge b_0\). Compare \(\theta_C\xi_C\) to \(\theta_C\) starting on \(U_C^{b'}\). The additive conductor ideal has exponent \(e\ell+1\) and \(v_C(X)=e\ell-D_0\) on each component, so the dual cosets are \((\alpha-X)U_C^{k'}\) and \((-X)U_C^{k'}\). The extra trace cancels \(\xi_C\) on the entire residual group. The ratio is
\(\xi(g(\alpha))^{-1}\theta(f(X)/X^4)^{-1}\phi_{\ell,L}(2\alpha).\)
By induction and Mackey the reference over \(F\) is the product of the four unramified twists of \(T\); this equals \((-1)^{a(T)}w_\ell(T)^4\), as the additive conductor contribution to the parity is even. The sign cancels the rectifier since \(v_L(g(\alpha))\) equals zero at integral depth and one at half-integral depth. The other endpoint is principal. This proves the second line of \eqref{eq:calculation-22}.

The tensor slope is \(\max(m,t)\), including equality since a rank-two test cannot contain an inverse member of the degree-four top orbit. Thus the conductor is \(8(1+\max(m,t))\). The compact calculation has retained the full test label and
its central value. Twisting that label by every unramified
unitary character preserves the ordinary coefficients and
gives the same centred identities. Since these twists translate
the spectral parameter, the two monomials have the same
exponent. This argument also applies at even source level. Both Euler factors and their duals are trivial by the positive tensor slope and unequal supercuspidal ranks. This extends the centred identities to all spectral parameters, and the determinant gives additive scaling. JPSS multiplicativity and the scalar identities handle generic nonsupercuspidal quadratic tests, including special representations (the tensor of the underlying character with the quartic has no inertia invariants).

\proofstep{4}{Recovery of the unramified field label}\hypertarget{proofstep:377750}{}  The trace pairing on \(U_L^{b_0}\) determines \(u\bmod\pp_L^{b_0}\) since \(m+1=2b_0\). Conversely the trace prescription on \(K_{b_0}\) is a character, invariant under the field group and agreeing with \(\Xi\) on the intersection. It gives a unique extension. For the intertwining criterion of compact induction, repeat the Cartan argument of Proposition~\ref{calcs:B1.3} with \(1+\pi^m x E_{ij}\) in place of the first-level elements. A noncentral Cartan diagonal forces an invariant proper residue subspace, contradicting regular ellipticity. An integral intertwiner must conjugate the two frequencies modulo \(\pi^{b_0}\) by the same trace pairing. Either frequency generates the full unramified algebra modulo \(\pi^{b_0}\); its automorphisms are the Frobenius powers by unramified lifting, and its invertible centralizer consists of multiplication units. Thus the intertwiner lies in \(J\) times a Frobenius action. This proves irreducibility and precisely the Frobenius ambiguity. The induced Weil representations have the same ambiguity by restriction and the degree-four first nontrivial top orbit. For different depths the minimum under scalar twists is \(m\), since translating the leading residue by a ground scalar cannot lower the degree. A scalar of height at most \(m\) translates the coefficient and multiplies the field label by its norm pullback. For translations of higher height the factor identities follow by moving the scalar to the test. This gives a well-defined inverse throughout these scalar orbits. No even quartic depth or smaller leading orbit is inferred here.
\end{proof}

\begin{proposition}[Regular quartic types at even integral depth]\label{calcs:B1.7}\label{calc:308h}
The correspondence for regular unramified quartic types in odd residue characteristic also holds at every positive even integral depth. It preserves the determinant and every individual scalar and quadratic factor, is bijective modulo Frobenius conjugacy, and extends to the common scalar orbits.
\end{proposition}
\begin{proof}
Keep the fields and character conventions of Proposition~\ref{calc:308g}, now with \(m=2j\ge2\). There is again a two-sided local construction with every individual scalar and quadratic factor. Here is a finite symplectic proof of the middle-digit identities, valid also when either field endpoint belongs to a proper subfield. Write \(k\) for the residue field of order \(q\), \(\Psi\) for the induced additive character, and \(\chi\) for the quadratic character of \(k^\times\). The following two computations take place over \(k\).

\proofstep{1}{Weyl operators and parity normalization}\hypertarget{proofstep:380449}{}  For a symplectic space of dimension \(2N\) use Weyl operators
\(T(v)T(w)=\Psi(\langle v,w\rangle/2)T(v+w).\)
In coordinates \(e_i,f_i\) paired by \(\langle e_i,f_j\rangle=\delta_{ij}\), the \(e\)'s act by multiplication by \(\Psi(e\cdot x)\), the \(f\)'s by translation \(F(x)\mapsto F(x-f)\). These operators span the full matrix algebra and have trace zero away from zero, by this model. Hence each symplectic \(d\) has an implementing operator unique up to scalar. It commutes with reflection \(x\mapsto-x\), since this implements \(-I\) and has trace one. Normalize it by equality of determinants on even and odd functions. The dimensions differ by one, so this gives a genuine unitary representation \(W\), compatible with orthogonal sums by tensor product (take the determinant ratio on the two parity spaces). Put
\begin{equation*}
\fitmath{.987\linewidth}{\gamma=q^{-1/2}\sum_{x\in k}\Psi(x^2/2),\qquad \gamma^2=\chi(-1).}
\end{equation*}
The Levi matrix \(\diag(B,B^{-t})\) acts by \(\chi(\det B)F(B^t x)\). Indeed the determinant ratio of the permutation is its permutation sign, equal to \(\chi(\det B)\) by transvections and scaling a coordinate. The upper shear by symmetric \(D\) acts by \(\Psi(x^tDx/2)\) since the two parity determinants of this multiplier agree. The quarter turn \(e\mapsto f,f\mapsto-e\) on one plane acts by \(\gamma^{-1}\) times the unitary Fourier transform with kernel \(\Psi(-xy)\): its square is the Levi action of \(-1\), and multiplying the turn by the shear of parameter 1 gives a matrix with cube \(-I\). Completing the square gives cube \(\gamma\) times reflection before including the turn scalar. These statements hold as well on restriction of scalars from a finite extension with trace character, using the same parity normalization.

Here is the matrix coefficient needed below. Let \(\mathcal L\) be the span of the \(e_i\), \(v\) its fixed unit vector (delta at zero), \(\mathcal K=\mathcal L\cap d^{-1}\mathcal L\) of codimension \(r\) in \(\mathcal L\). Choose a basis \(H\) of \(\mathcal K\), and columns \(B,P\) completing \(H,dH\) to bases of \(\mathcal L\). Then, with determinants in the chosen \(\mathcal L\)-basis,
\begin{equation}\label{eq:calculation-23}
\fitmath{.86\linewidth}{(v,W(d)v)=q^{-r/2}\gamma^{-r}
 \chi\big(\det[B,H]\det[P,dH]\det(\langle P_i,dB_j\rangle)_{ij}\big).}
\end{equation}
The inner product is linear in its second entry. Changes of the choices multiply the discriminant by a square. For the turn on the first \(r\) planes this is the Fourier formula. Multiplication on either side by an element preserving \(\mathcal L\) changes both sides by the quadratic character of its determinant on \(\mathcal L\), by the two triangular formulas. These cases suffice: two Lagrangians meeting in dimension \(N-r\) can be taken to the coordinate pair by extending a basis of their intersection and choosing dual bases in its symplectic quotient.

\proofstep{2}{The compact label and scalar signs}\hypertarget{proofstep:383414}{}  In rank \(n=4\) or \(2\) let \(K/F\) be unramified of degree \(n\), and choose a field character \(\Xi_n\) with regular top frequency. Write \(A\) for multiplication by the scaled frequency chosen so that
\begin{equation*}
\fitmath{.987\linewidth}{\Xi_n(1+Z)=\phi_{m,K}(A(Z-Z^2/2)),\quad Z\in\pp_K^j}
\end{equation*}
(where a field multiplication operator also denotes its scalar). This choice exists by truncated logarithm and trace duality since \(3j\ge m+1\), and is unique modulo \(\pi^{j+1}\). Put
\begin{equation*}
\fitmath{.987\linewidth}{\mathcal V_A=M_n(k)/k_n,\qquad
 \langle Y,Z\rangle=\tr(\bar A[Y,Z]).}
\end{equation*}
The radical before quotienting is exactly the field centralizer. On \(K^\times K_j^{(n)}\) take
\begin{equation}\label{eq:calculation-24}
\fitmath{.86\linewidth}{\Lambda_n(1+Z)=
 \phi_m(\tr(A(Z-Z^2/2)))\,T(\overline{\pi^{-j}Z}),\quad
 \Lambda_n(a)=\Xi_n(a)\, W(\Ad_{\overline{a\pi^{-v_K(a)}}}).}
\end{equation}
The commutator term in the truncated logarithm is precisely the Weyl cocycle. The intersection and conjugation laws are immediate, giving a representation irreducible already on \(K_j^{(n)}\). Its Weil label is
\begin{equation}\label{eq:calculation-25}
\fitmath{.86\linewidth}{\xi_n(a)=(-1)^{v_K(a)}\Xi_n(a)\,
       \chi(N_{k_n/k}(\overline{a\pi^{-v_K(a)}})).}
\end{equation}
In particular the two central characters agree after induction, since \(n\) is even.

To verify \eqref{eq:calculation-25}, first note that for a regular \(a\in k_n^\times\)
\begin{equation}\label{eq:calculation-26}
\fitmath{.86\linewidth}{\tr W(\Ad_a)=-\chi(N_{k_n/k}a).}
\end{equation}
Indeed the endomorphisms of \(k_n\) are the sum of the maps \(x\mapsto b x^{q^i}\) for \(0\le i<n\). Omit \(i=0\); the summands pair only for opposite indices by the trace (the trace of a nonidentity Frobenius monomial is zero by conjugation by multiplication units). For \(n=4\), indices 1 and 3 give a split pair on which the trace is 1: on the first summand the multiplier is \(a/a^q\), of norm one and with zero fixed space. The remaining index \(n/2\) gives a symplectic plane over \(k'=k_{n/2}\) with form traced to \(k\), since the form there is the trace of a multiple of \(b c'-b' c\), with prime denoting the involution. The action is multiplication by \(z=a/a'\ne1\). On a plane over \(k'\) a determinant-one matrix \(g\) with nonzero lower left entry \(c\) and trace different from 2 has Weil trace \(\chi_{k'}(\tr g-2)\). Indeed factor it as upper shear, Levi of \(1/c\), turn, upper shear, with shear parameters \(g_{11}/c,g_{22}/c\); the diagonal of the Fourier kernel sums with quadratic coefficient \((\tr g-2)/(2c)\). The same trace formula holds at \(g=-I\) by reflection. Here \(z+z^{-1}-2=(a-a')^2/(aa')\), and the numerator is a nonsquare in \(k'\). This proves \eqref{eq:calculation-26}.

For any scalar twist of height at most \(m\), absorb its quadratic-logarithm coefficient into \(A\). The symplectic form stays fixed, and the scalar character multiplies \(\Xi_n\) by the norm pullback because the logarithm of a determinant is the trace of the logarithm to this precision. Write \(a=\bar A\) after translation. The Godement--Jacquet test on \(K_{j+1}\) has dual shell \(A K_j\) at scale \(\phi_m\). Remove the common additive trace and field endpoint. The remaining integral is the normalized sum on \(M_n(k)\) of
\(\Psi(\tr(aY^2)/2)\, T(-Y)W(\Ad_a)^{-1}.\)
Indeed the inverse coefficient in \eqref{eq:calculation-24} cancels the linear trace and leaves this quadratic term. Self-dual volume per digit gives \(q^{-n^2/2}\). Split off the field summand, orthogonal for this quadratic form to all the nonidentity Frobenius summands. Its normalized sum is exactly the remaining Tate integral. Identify \(\mathcal V_A\) with the latter off-field summands. On them
\begin{equation*}
\fitmath{.987\linewidth}{Q=q^{-\dim\mathcal V_A/2}\sum_{Y\in\mathcal V_A}
          \Psi(\tr(aY^2)/2)T(-Y)}
\end{equation*}
has trace 1 and satisfies \(QT(X)=T(aXa^{-1})Q\), by translating \(Y\) and using the Weyl law (the cross term on the left is \(\tr(aXY)\)). By \eqref{eq:calculation-26}, \(QW(\Ad_a)^{-1}=-\chi(Na)I\). This is exactly the unramified induction constant \((-1)^{m+1}=-1\) times the unit correction in \eqref{eq:calculation-25}. Higher scalar twists use the two-shell argument of Proposition~\ref{calcs:B1.6}, since \(\lceil h/2\rceil\ge j+1\) and the field endpoint after removing the central scalar is principal. This also identifies the rank-two normalization with the local one, by the scalar converse in rank two. No sign of an unspecified extension of the finite representation has been used.

\proofstep{3}{Equal quadratic depth}\hypertarget{proofstep:388266}{} Suppose that the quadratic test has depth \(t=m\).  Transfer a scalar-leading twist to the source, so the remaining equality case has regular unramified quadratic frequency. We use the unit chart of Proposition~\ref{calcs:B1.6} with \(\ell=m,\alpha=\pi^m\beta\), both ordinary coefficients chosen by the quadratic logarithm on \(U^j\). Write \(A=M_\alpha,\ G=M_X\), with the negative test convention giving coefficient \(-G\). Put \(R=M_{g(\alpha)},\ S=-f(G)\), and \(a_1=-\Tr\alpha-2p\) as in Proposition~\ref{calcs:B1.6}. Factor from the compact centred integral
\begin{equation}\label{eq:calculation-27}
\fitmath{.86\linewidth}{\Xi_4(g(\alpha))^{-1}\Xi_2(f(X))^{-1}\phi_m(-2a_1).}
\end{equation}
The central minus in \(S\) cancels the functional-equation sign. In the following finite calculation all matrices are reduced to \(k\). Work on \(\mathcal V_A\oplus\mathcal V_{-G}\) of dimension 14 with \(\mathcal L\) the two strictly upper spaces, a Lagrangian since strictly upper products have zero trace against the Hessenberg coefficients and the field radicals contain no nilpotents. Denote by \(v\) its fixed unit vector. Set
\begin{equation*}
\fitmath{.987\linewidth}{d=\Ad_R\oplus\Ad_S,\qquad
 \iota(Y)=(\diag(Y,0_2),Y),\qquad
 \mathcal U=\iota(M_2(k)).}
\end{equation*}
Here \(\iota\) is injective and \(\mathcal U\) is isotropic by \(A_{11}=G\). Its intersection with \(\mathcal L\) is the line \(\iota(E_{12})\): in the quartic summand a field multiplier differing from \(\diag(Y,0)\) by a strictly upper matrix has last row zero and must vanish.

The residual compact value is
\begin{equation}\label{eq:calculation-28}
\fitmath{.86\linewidth}{q^4(v,W(d)^{-1}P_{\mathcal U}v),\qquad
 P_{\mathcal U}=q^{-4}\sum_Y T(\iota(Y)).}
\end{equation}
For clarity, the unit determinant support argument cited in Proposition~\ref{calcs:B1.6} gives direct volume at \(K_{j+1}\), dual variable \(C^{-1}k_2,\ k_2\in K_j\), and column of volume \(q\). The quotient of the two group volumes is \(q^3\). For \(k_2=1+\pi^j\widetilde Y\), after extracting the two upper phases the type arguments are \(R^{-1}\diag(k_2,I)\) and \(S^{-1}k_2\). Their linear and quadratic logarithmic phases cancel exactly since \(A_{11}=G\). The Whittaker vector and functional are the fixed line and its dual by \eqref{eq:calculation-24}, because the strictly upper quadratic trace is zero. The unipotent intersection with the inducing group is the upper subgroup in \(K_j\), by fixing the first vector modulo \(\pi^j\). Thus these compact coefficients give the normalized Whittaker values. Averaging over all \(Y\) accounts for the left upper quotient, giving \eqref{eq:calculation-28}.

We compute \eqref{eq:calculation-28} directly, retaining the orientation of the two Lagrangians. Set \(H=E_{12}\), \(a=a_1\), and write vectors of \(\mathcal L\) as
\begin{equation*}
\fitmath{.987\linewidth}{X_*=\left(\begin{pmatrix}xH&B\\0&yH\end{pmatrix},\, zH\right).}
\end{equation*}
We use ordered coordinates
\((B_{11},B_{21},z-x,x,B_{12},B_{22},y)\)
on \(\mathcal L\), writing their basis as \(e_1,\ldots,e_7\). The last four span \(\mathcal L\cap\mathcal U^\perp\). Indeed the pairing with \(\iota(Y)\) is the trace against \(Y\) of
\begin{equation*}
\fitmath{.987\linewidth}{\begin{pmatrix}-x&p x-B_{11}\\0&x-B_{21}\end{pmatrix}-[G,zH].}
\end{equation*}
The three vectors
\begin{equation*}
\fitmath{.987\linewidth}{f_1=\iota(-E_{21}-pE_{11}),\quad f_2=\iota(-I_2),\quad
 f_3=\iota(E_{11})}
\end{equation*}
are dual to the first three \(e\)'s; complete to symplectic coordinates. Write \(w\) for the turn on the first three planes. Then \(w\mathcal L=\mathcal U+(\mathcal L\cap\mathcal U^\perp)\), and the translation model gives \(P_{\mathcal U}v=q^{-3/2}\gamma^3W(w)v\). So \eqref{eq:calculation-28} is \(q^{5/2}\gamma^3\) times the conjugate of \((v,W(w^{-1}d)v)\).

Here are the entries for \eqref{eq:calculation-23} applied to \(w^{-1}d\). Equivalently use the target basis \(w e_i\), pairing its vectors with \(dX_*\). In the polynomial basis
\begin{equation*}
\fitmath{.987\linewidth}{R=\begin{pmatrix}0&C\\I&D\end{pmatrix},\quad C=S(I-aH),\quad
 D_{21}=-a,\quad D_{22}-D_{11}=a(p+a),\quad
 A_{22}=\begin{pmatrix}0&b\\1&-p-a\end{pmatrix}}
\end{equation*}
with \(b\) the upper right entry. Write \(A_{21}=H,\ A_{12}=S H\). Define
\begin{equation*}
\fitmath{.987\linewidth}{\begin{aligned}
 V_0&=y-z,\qquad U_0=B_{21}-V_0,\qquad
 W_0=B_{22}+(p-a)y+aB_{21}-pz,\\
 L_1&=B_{11}-B_{22}-(p+2a)B_{21}+a(x+y),\\
 L_2&=B_{12}+(D_{22}-b)B_{21}-a(p+a)y+D_{22}(y-x).
 \end{aligned}}
\end{equation*}
Then the pairing of \(dX_*\) with \(\iota(Y)\) is the trace against \(Y\) of
\(S\left(\begin{smallmatrix}U_0&W_0\\0&V_0\end{smallmatrix}\right)S^{-1}\).
Its pairings with \(e_5,e_6,e_7\) are \((L_1,L_2)C^{-1},0\), respectively. To verify, conjugate \([A,X_{*,4}]\) by \(R\). Before conjugation it has blocks \(P=[G,xH]-BH,\ Q=GB-BA_{22}-xHSH,\ 0,\ T_0=HB+[A_{22},yH]\). The term \(-xHSH\) in \(Q\) has zero second row, so it does not change the two entries used in \(L_1,L_2\). After conjugation its diagonal blocks are \(CT_0C^{-1},P\) and lower block \((Q+DT_0-PD)C^{-1}\). Subtract \(S[G,zH]S^{-1}\) for the test contribution in the first diagonal block. This gives the stated entries.

\proofstep{4}{Orientation of the commutator pairing}\hypertarget{proofstep:393585}{}  One can check the kernel without inverting the full pairing matrix. Write \(D_{11}=d_0\), so \(b=d_0-n\) for \(g(Z)=Z^2+pZ+n\). Subtraction of the test commutator gives
\begin{equation*}
\fitmath{.987\linewidth}{(I-aH)T_0(I+aH)-[G,zH]=
       \begin{pmatrix}U_0&W_0\\0&V_0\end{pmatrix},
 \qquad e_2^t(Q+DT_0-PD)=(L_1,L_2).}
\end{equation*}
At their simultaneous zero the full matrix identity is
\(R X_{*,4}=\diag(ySHS^{-1},xH)R\).
In target coordinates the first four vectors \(f_1,f_2,f_3,\iota(H)\) have columns \((-p,0,-1,0), ( -1,0,0,-1),(1,0,0,0),(0,1,0,0)\) in the indicated row-major order. This determinant is \(+1\). Moving the fourth vector past \(e_5,e_6\) costs an even permutation. The pairing reversal in the next paragraph is on five directions. These identities use no division by an entry of \(S\).

The change of coordinates to
\((U_0,W_0,V_0,L_1,L_2,y,x)\) has determinant \(-1\), by expansion in the last two rows. Hence the common intersection has dimension two. With the first five new coordinates zero we have \(z=y,\ B_{21}=0,\ B_{11}=-ax,\ B_{22}=ay,\ B_{12}=a(p+a)y-D_{22}(y-x)\). Direct conjugation sends the two kernel vectors in order \(y,x\) to \(\iota(SHS^{-1}),e_7\). For the complement on the target take the images under \(\iota\circ\Ad_S\) of \(E_{11},E_{21},E_{22}\), then \(e_5,e_6\). These five columns followed by the two kernel images have determinant \(+1\) in the \(w e_i\) basis: conjugation on \(M_2\) has determinant 1, and \(f_1,f_2,f_3,\iota(H)\) have determinant 1 in the order \(11,12,21,22\). For the source take the first five new coordinate vectors and the two kernel vectors. The pairing in \eqref{eq:calculation-23} places the target first, reversing each of the five signs above; its determinant is \(-(\det C)^{-1}\). Thus the discriminant in \eqref{eq:calculation-23} is \((\det C)^{-1}\). Since \(r=5\) and \(\gamma^8=1\), \eqref{eq:calculation-28} is
\begin{equation}\label{eq:calculation-29}
\fitmath{.86\linewidth}{\chi(\det C)=\chi(N_{k_2/k}(f(X))).}
\end{equation}
The argument required only invertibility of \(R,S\), not regularity of their residues.

On restriction to \(W_L\), the two characters in the test have coefficients \(-X_i\) for the conjugates \(X_i\). Their products with \(\xi_4\) have quadratic-logarithm coefficients \(\alpha-X_i\), by the log norm identity. The two endpoints give \eqref{eq:calculation-27}, since the two quadratic unit characters in \eqref{eq:calculation-25} cancel by the resultant identity \(N_{L/F}g(\alpha)=N_{E/F} f(X)\). The unramified induction constant is squared. The remaining normalized Tate sums are the two quadratic Gauss sums on \(k_4\) with phases \(\Psi_{k_4}((\bar\alpha-\bar X_i)y^2/2)\). Their product is \(\chi(N_{k_4/k}g(\bar\alpha))\), since the square of the normalized Gauss sum at coefficient 1 is \(\chi_{k_4}(-1)=1\). This equals \eqref{eq:calculation-29}. Thus equality holds with the individual sign.

\proofstep{5}{Unequal quadratic depths and inverse}\hypertarget{proofstep:396581}{}  For \(t<m\), remove scalar twists and hold the quartic
source fixed. Compare the given test with the spherical
\(1\boxplus1\), whose companion polynomial is \(g_0(Z)=Z^2\).
We obtain
\begin{equation*}
\fitmath{.987\linewidth}{\frac{w_m(\Pi\times\tau)}{w_m(\Pi)^2}
  =\Xi_4(\alpha^2/g(\alpha))\lambda_\tau(f(X))^{-1}
                       \phi_m(-4\Tr_{E/F}X).}
\end{equation*}
Since \(\bar g=Z^2\), the quartic bases, upper lines, quadratic-logarithm corrections on the quartic middle digit and the full operator at \(\alpha^{-2}\) agree in the comparison with the test \(1\boxplus1\). The change of endpoint is principal. On the test the lower part is in the ordinary subgroup since \(j\ge\lfloor s/2\rfloor+1\) for lower integral depth \(s\), and at depth \(s-1/2\) the diagonal depth \(j\) and lower depth \(j+m-s\) suffice in the chain. With \(1+B=u(d)L_B\), \(d=B_{12}/(1+B_{22})\), dividing its negative Whittaker phase by \(\phi_m(-\tr(GB))\) leaves \(\Psi(Y_{12}Y_{22})\), \(Y=\overline{\pi^{-j}B}\), since \(\bar G=E_{21}\). After conjugating past the endpoint in the test projection, the cross term \(\Psi(-\tr(E_{21}Y\bar H_j))\) for a projector digit \(\bar H_j\) and this correction are the same for both tests. Thus the signed ratio survives unchanged. For unramified \(E\) compare each lifted Tate integral with that of \(\xi_4\) on the dual shell \(U_L^j\); the lower character is linear there, so the difference of Fourier phases cancels. For ramified \(E\) use the two cosets of \(U_{EL}^m\) in Proposition~\ref{calcs:B1.6}. The lower character still cancels the difference, since \(2m>2s-1\). No linearity of the common \(\xi_{4,EL}\) is needed. The denominator is \(w_m(V)w_m(V\eta)\), with \(w_m(V\eta)/w_m(V)=\eta(N\alpha)^{-1}\) by the tame endpoint. This proves the ratio also in the ramified case.

For \(t>m\) the entire integral-depth comparison of Proposition~\ref{calcs:B1.6} still uses only \(K_{j+1}\) on the weighted lower factor. The two-shell arithmetic proof applies verbatim. In the half-integral chart the only extra check is \(a=m+1=2j+1\). The weights are \(0,1,1,2\). In \(1+\frP^a\) every diagonal change has depth at least \(j+1\); a lower entry of depth \(j\) must go from a column of chain weight 0 to a row of chain weight 1, so acquires at least one physical weight. In particular entry \(32\), with no weight gain, already has depth \(j+1\). The endpoint \(g(\alpha)/\pi\) is a ground unit times a principal unit, so acts by a scalar. This proves the higher tests without an even-depth scalar action assumption on an arbitrary residue unit. Conductors, Euler factors, scaling and generic tests follow as in Proposition~\ref{calcs:B1.6}.

Finally a regular compact label determines its principal-unit scalar. Indeed conjugation by a principal field unit fixes each middle digit and preserves the ordinary character. More explicitly, for \(Z\in\pi^j M_n(\OO_F)\) the difference \(aZa^{-1}-Z\) is in \(\pi^{j+1} M_n\) for a principal field unit \(a\); pairing with the field coefficient gives trace zero and multiplication by \((1+Z)^{-1}\) changes that pairing only in grade \(2j+1\). Thus these units commute with the compact representation and act scalarly. This scalar fixes the logarithm coefficient modulo \(\pi^{j+1}\). After \eqref{eq:calculation-24} the only freedom is a character of the field group trivial on \(U_K^1\): the Weyl action with fixed radical is unique, and its extension in \eqref{eq:calculation-24} makes the group quotient abelian, so an irreducible extension has multiplicity one. Conversely \eqref{eq:calculation-25} recovers \(\Xi_n\) from any inducing character with regular leading residue. The Cartan argument of Proposition~\ref{calcs:B1.6} uses the ordinary character on \(K_{j+1}\), now determining the scaled frequency modulo \(\pi^j\), enough to put every intertwiner in \(K^\times K_j\) times Frobenius. Compact induction and Weil induction therefore both identify precisely the Frobenius orbits. Common scalar translates work by the logarithm identity and transfer of higher twists as in Proposition~\ref{calcs:B1.6}.
\end{proof}

\begin{lemma}[Depth and the standard conductor]\label{calcs:B1.8}
For a supercuspidal representation \(\pi\) of \(\GL_n(F)\), \(n>1\), the standard conductor and depth satisfy
\[
a_F(\pi)=n\bigl(1+\operatorname{depth}(\pi)\bigr).
\]
Here the conductor is normalized using an additive character of conductor ideal \(\OO_F\).
\end{lemma}
\begin{proof}
For use in Propositions~\ref{calc:308i}--\ref{calc:308k} and the other compact depth arguments, here is a proof independent of any correspondence or transfer. Let \(\pi\) be supercuspidal on \(\GL_n(F)\), \(n>1\), and take \(\psi\) trivial on \(\pp_F\) and nontrivial on \(\OO_F\). Then its standard conductor for an additive character trivial exactly at ideal \(\OO_F\) is \(n(1+D)\), where \(D\) is its depth.

\proofstep{1}{Attainment of minimal depth}\hypertarget{proofstep:401651}{}  We use apartment coordinates, allowing the basis to vary. For deeper invariants at \(d\ge0\) put \(a_{ij}=\lfloor d-w_i+w_j\rfloor+1\). After integral shifts put \(0\le w_i<1\), so at bounded \(d\) there are only finitely many arrays. To retain these invariants at \(x_i,D\), suffice it that \(x_i-x_j\le D-a_{ij}+1\). These inequalities are feasible precisely when the edge lengths \(D-a_{ij}+1\) have no negative cycle, by taking shortest paths from an additional vertex. For each array the smallest nonnegative \(D\) is the maximum of zero and the cycle means of \(a_{ij}-1\) on simple cycles. Minimize over the occurring arrays for \(d\) bounded by any initial depth with invariants. This attains the infimum, with weights in \(e^{-1}\mathbb Z\) for the reduced denominator \(e\) of \(D\).

\proofstep{2}{Graded operators at positive depth}\hypertarget{proofstep:402464}{} Suppose first that \(D>0\).  Write \(m=eD\) and use the trace character and graded operator \(A\) of Proposition~\ref{calcs:B1.11}. The splitting obstruction proved in its first three paragraphs works for arbitrary \(e,n\): the two graded summands exist by the primary idempotents of \(A^e\), and the full commutator between them is invertible, hence every homogeneous component is an isomorphism with grade shifted by \(-m\). The descent of the upper invariants and the opposite Jacquet argument there use only these two facts, the perfect pairing of opposite grades and \(m\ge1\). The nilpotent case is impossible by the same acyclic perturbation, decreasing all the grades where the character is nontrivial and then decreasing the depth slightly. Thus \(A\) is invertible. In particular all \(e\) layers have dimension \(n/e\), since the shift is coprime to \(e\).

Take a matrix coefficient equal to this character on \(1+\frP^m\), normalized at one. As Godement--Jacquet test function take the inverse character on this set extended by zero to matrices. The direct integral is a nonzero constant. By trace duality the Fourier transform is supported on a single coset \(\pm\beta+\frP^{1-m}\). Every matrix there has determinant valuation \(-nm/e\), since it induces the same invertible shift up to sign. The functional equation, with both standard Euler factors one, gives conductor exponent \(nD\) at \(\psi\), hence \(nD+n\) at conductor ideal \(\OO_F\). This also proves the conductor computation on any occurring invertible grade without first assuming that the chosen depth is minimal.

\proofstep{3}{Finite cuspidality at depth zero}\hypertarget{proofstep:404077}{} Suppose now that \(D=0\).  The weights can be taken integral, so \(K_1=1+\pp_F M_n(\OO_F)\) fixes a nonzero vector. We include the finite cuspidality argument. If this space contains a noncuspidal constituent for \(\GL_n(k)\), refine a proper flag with radical invariants until on those invariants there is a tensor of cuspidals for the successive diagonal blocks. Take a nonzero vector in this tensor. We use the following finite observation.

For two adjacent blocks with prescribed cuspidals, averaging from invariants of one rectangular radical to those of the opposite radical is injective on that isotypic space. Indeed for the two-block group, let \(P\) project to the radical invariants of the given diagonal type and \(P'\) to the opposite ones. In the finite group algebra the corner cut out by \(P\), restricted to operators commuting with the diagonal group, has dimension one unless the two cuspidals are isomorphic, when it has dimension two. To see this, decompose into parabolic double cosets by the intersection dimensions of the two flags. A split of either block forces invariants for the proper radical of that split in one cuspidal (the corresponding matrices lie in the other flag radical). Only whole-block permutations remain, each contributing one by Schur's lemma when it preserves the labels. In the first case \(PP'P\) is a positive nonzero multiple of \(P\): the identity coefficient of \(PP'\) is positive, since the radicals are opposite and the common central type idempotent of the diagonal group is self-adjoint. In the second case let \(s\) swap the blocks. To obtain an
operator commuting with the diagonal group we also need the
tensor flip. Let \(e\) be the central idempotent of the common
tensor type in the diagonal group algebra, and let \(J\) be the
element of this matrix summand acting by the flip on the two
identical unitary factors. Then \(J^*=J,\ J^2=e,\ sJs^{-1}=J\),
and \(J\) commutes with both radical averages. Thus
\(A=JP s P\) is self-adjoint and commutes with the diagonal
group, since \(J\) implements conjugation by \(s\) on that
summand. We have \(A^2=P s P s P=PP'P\), with strictly positive
identity coefficient by the same opposite-radical calculation.
As \(A\) is supported on the swap double coset, \(P,A\) span
the two-dimensional commuting corner. Hence \(A^2=cP+c'A\)
with \(c>0\), proving invertibility on the range of \(P\). This proves the observation in every representation. For adjacent blocks of a longer flag all other radical entries form a common normal subgroup in the parabolic merging those blocks. We apply the observation on its invariants. In particular moving the first block to the end gives an injective average: the crossed rectangular entries belong to the same abelian rectangle and their product average is its full average.

Let \(N\) be the rectangle from all remaining blocks into the first and \(\bar N\) its opposite. Our vector is fixed by \(N(\OO_F),\bar N(\pp_F)\) and the level-one diagonal subgroup. Inductively average from \(N(\pp_F^{-a})\) to \(N(\pp_F^{-a-1})\), beginning at \(a=0\). Before this step the vector is fixed by the former, by \(\bar N(\pp_F^{a+1})\) and the level-one diagonal subgroup. These contain the generators of the first congruence subgroup at the lattice scaled by \(\pi^{-a-1}\) on the first block. On its finite quotient the vector is fixed by the opposite rectangle and carries the same internal flag invariants and cuspidal labels. The preceding finite observation in reverse order makes the new average nonzero. It retains the internal data by equivariance and the new first congruence invariance by normality. Thus all these averages are nonzero, contradicting vanishing of the proper Jacquet module. This proves finite cuspidality.

Now take the indicator of \(1+\pp_F M_n(\OO_F)\) and a coefficient of vectors of the finite type pairing to one. Its Fourier transform is a constant times \(\psi(\pm\tr X)\) on integral matrices and zero elsewhere. On matrices singular modulo \(\pp_F\) the left compact average in the dual integral vanishes: the residue image is fixed pointwise by a proper parabolic radical (choose a proper nonzero subspace containing it if the image is zero). The phase is invariant and the coefficient has no such invariants. Only determinant valuation zero remains. This gives exponent zero at \(\psi\), finishing the proof. All arguments work in both field characteristics.
\end{proof}

\begin{proposition}[Quartic types of odd minimal Swan conductor]\label{calcs:B1.9}\label{calc:308i}
In odd residue characteristic, the totally ramified quartic types of odd scalar-minimal Swan conductor correspond bijectively to the Weil inductions with the tame correction character determined by the permutation determinant and induction constant. The correspondence preserves determinants and all scalar and quadratic factors, and extends to their full scalar orbits.
\end{proposition}
\begin{proof}
Let \(m\ge1\) be odd, \(D=m/4,\ b=(m+1)/2\). Take a totally ramified quartic \(K/F\), necessarily tame, \(\psi\) of conductor ideal \(\pp_F\), and \(v_K(\beta)=-m\). Let \(\frP^l\) denote the endomorphisms shifting the fractional-ideal chain of \(K\) by at least \(l\), \(U^l=1+\frP^l\) for \(l>0\). Take a character \(\Xi\) of \(K^\times\) with coefficient \(\beta\) on \(U_K^b\) for \(\psi_K\). On \(J=K^\times U^b\) use \(\Lambda|_{K^\times}=\Xi\), \(\Lambda(1+Y)=\psi(\tr(\beta Y))\). These prescriptions agree since the trace conductor of \(\psi_K\) is \(\pp_K\); they define a character since \(2b-m=1\). Write
\begin{equation*}
\fitmath{.987\linewidth}{\delta=\det\Ind_{K/F}1,\quad
 \lambda=\lambda_{K/F}(\psi),\qquad
 \nu|_{F^\times}=\delta,\quad \nu|_{U_K^1}=1,\quad \nu(\beta)=\lambda.}
\end{equation*}
The last three requirements define a unique character. Choose a uniformizer \(\rho\) with \(\rho^4=t_0\in F^\times\) by lifting the fourth root of a principal unit. The discriminant square class is \(-t_0\), so \(\delta(t_0)=1\) by the Hilbert symbol identity. Thus \(\delta\) is trivial on the ground representative of \(\beta^4\) modulo principal units. Also \(\lambda^2=\delta(-1)\) by epsilon duality, so \(\lambda^4=1\). The quotient by \(F^\times U_K^1\) is cyclic of order four generated by \(\beta\). Changing the coefficient within its ordinary coset leaves \(\nu\) unchanged. Set
\begin{equation*}
\fitmath{.987\linewidth}{\Pi=\mathrm{c\!-\!Ind}_J^{\GL_4(F)}\Lambda,\qquad
 V=\Ind_{K/F}(\Xi\nu),\qquad V_0=\Ind_{K/F}\nu .}
\end{equation*}
Then \(\det V=\Xi|_{F^\times}\) and \(V_0\) is tame with trivial determinant.

\proofstep{1}{Quartic exhaustion and inverse}\hypertarget{proofstep:410272}{}  On the Weil side take a rank-four irreducible of Swan \(m\). An irreducible wild-inertia constituent is one-dimensional, since its degree is a power of the odd residue characteristic and divides four. For the stabilizer \(W_E\) of a wild character, \(E/F\) is tame of degree at most four. The determinant on the isotypic subspace restricts to a power of that character prime to the residue characteristic, hence has the same wild break, \(e(E/F)m/4\) over \(E\). A character has integral break, forcing \(e(E/F)=4\). Thus the stabilizer space is a line and the representation is induced as asserted. Conversely, pass to a normal closure of \(K\), unramified over \(K\) after adjoining fourth roots of unity. The four conjugate characters have distinct top frequencies since their leading coefficients differ by the four roots raised to the power \(-m\). Unramified norm lifting preserves this distinction. The wild character therefore recovers the stabilizer and its line, up to conjugacy.

On the group side depth \(D\) is attained by the local argument immediately above. Compare \cite[Propositions~2.5 and~2.6]{ABPSDepth}. At an apartment point with weights \(w_i\), the grade of an entry is \(v_F(y_{ij})+w_i-w_j\). Choose a character on the grade \(D\) quotient occurring on the deeper invariants. Draw an edge \(j\to i\) for a nonzero character component. Acyclicity would allow an arbitrarily small perturbation of the weights decreasing the grade of each such entry, so the new group at depth \(D\) would fix the vector (no strictly lower grade crosses \(D\)). Discreteness at that point would then give a smaller depth. Along a cycle the length times \(D\) is integral, so a cycle uses all four indices. The weights modulo 1 are the four quarter grades, giving a complete lattice chain. As \(U^b/U^{m+1}\) is abelian, extend the occurring eigenvector by choosing an occurring character of that group above the given one. The trace pairing gives a coefficient \(\beta\in\frP^{-m}\) modulo \(\frP^{1-b}\), with every leading cyclic entry nonzero. Indeed the annihilator of \(\frP^l\) is \(\frP^{1-l}\), by entrywise pairing. Thus \(\beta\) shifts every vector's chain grade by exactly \(-m\). Its first four powers on any nonzero vector have distinct grades modulo four, so no proper invariant subspace exists. The resulting field \(K=F[\beta]\) is totally ramified: in a polynomial of degree at most three the grades of the nonzero terms are distinct modulo four, and the minimum is the exact shift. This gives its valuation and identifies the chain with the fractional ideals. The ordinary eigenspace is finite dimensional by admissibility and is stable under \(K^\times\), so an eigenline supplies \(\Lambda\).

For completeness, intertwining of two ordinary characters implies intersection of their coefficient cosets after conjugation: the dual of an intersection of two lattices is the sum of their duals. Every element of \(\beta+\frP^{1-b}\) is conjugate by \(U^b\) into \(\beta+\pp_K^{1-b}\). Indeed \(\Ad_\rho\) has order four, preserves each lattice, and averaging splits off its fixed algebra \(K\). On the complementary summand \(1-\Ad_{\rho}^{-m}\) is invertible integrally by the cyclic averaging identity. Since \(\beta\) is a ground unit times \(\rho^{-m}\) modulo relative grade one, conjugation by \(1+Y\), \(Y\in\frP^l\), can remove any complementary error of grade \(l-m\) modulo \(l-m+1\), starting at \(l=b\): the linear change is \((Y-\Ad_\beta Y)\beta\). Iteration converges. Every element obtained still generates \(K\). Hence, after the two compact corrections, a full intertwiner carries one field to the other by centralizers, and therefore carries its fractional-ideal chain to the other up to shift. It must match the field characters. For self-intertwining no nontrivial field automorphism fixes the top character by the four-frequency argument. This gives irreducibility by compact induction and precisely field conjugacy on labels. It also proves the exhaustion assertion above by Frobenius reciprocity.

\proofstep{2}{Scalar signs}\hypertarget{proofstep:414458}{}  The Godement--Jacquet test on \(U^b\) has dual shell \(\beta U^b\), since \(b-m=1-b\). At the centre the determinant and volume cancel by duality of the two lattices. Hence
\(w(\Pi)=\Xi(\beta)^{-1}\psi_K(\beta)=w(V)\)
by the analogous single Tate shell and the defining value of \(\nu\). For a scalar of height \(h<D\), take its coefficient \(c\) on \(U_F^{\lceil b/4\rceil}\) when \(2\lceil b/4\rceil>h\), as holds here. The determinant on \(U^b\) linearizes since the \(r\)-th elementary term has valuation at least \(\lceil rb/4\rceil\), by cyclic products of entries. The twist shifts \(\beta\) to \(\beta+c\) and multiplies \(\Xi\) by the norm lift. The correction stays fixed since \(v_K(c)>-m\).

For \(h>D\) compare with four trivial characters twisted by the scalar, starting on \(U^{2h+1}\). Trace and determinant linearize there since \(\lceil(2h+1)/4\rceil=\lfloor h/2\rfloor+1\) and \(\lceil(4h+2)/4\rceil=h+1\). The dual shells at \(c+\beta,c\) have common residual group \(U^{2h}\), on which the difference of Fourier phases cancels the quartic type because \(2h\ge b\). The reference spherical vector is fixed by the chain units. On the Weil side compare against \(V_0\) with the same twist, using \(U_K^{2h+1}\) and \(U_K^{2h}\) in Tate's formula. The resulting endpoint quotient is identical, since \(\nu(1+\beta/c)=1\). The reference is the fourth power by the following elementary tame comparison. For a positive-height character \(\mu\) with ordinary coefficient \(c\) and a determinant-one tame semisimple representation, decompose the latter by Frobenius orbits on inertia into inductions of tame characters from unramified extensions. For each inducing character \(\theta\), relative to the induction of the trivial character the Tate integral gains precisely \(\theta(c)^{-1}\) by the residual shell. The unramified translates of \(\mu\) in that reference contribute its root to the power of the degree times the inverse permutation determinant at \(c\), by the unramified twist law. Thus the total correction is the inverse determinant at \(c\), hence one. This applies here to \(V_0\), and over a quadratic test field to \(V_0|_{W_E}\) followed by induction. This gives all scalar signs and conductor \(4+4\max(h,D)\).

\proofstep{3}{Quadratic tests below \(D\)}\hypertarget{proofstep:416730}{} Suppose that the quadratic test has depth \(t<D\).  Move any scalar part to the source and write \(T=\Ind_{E/F}\theta\) as in Proposition~\ref{calc:308g}. Work first without scaling: \(X\) is the negative ordinary coefficient of the test for \(\psi_E\), \(g(Z)=N_{E/F}(Z-X)=Z^2+pZ+n\), \(G\) its companion, \(f(Z)=N_{K/F}(Z-\beta)\). For depth zero take \(g=Z^2\), \(X=0\), and use the nilpotent companion on the group side. Put \(H=g(\beta)\). The result is
\begin{equation}\label{eq:calculation-30}
\fitmath{.86\linewidth}{w(\Pi\times\tau)=\Xi(H)^{-1}\lambda_\tau(f(X))^{-1}
           \psi(2\Tr_{K/F}\beta-4\Tr_{E/F}X).}
\end{equation}
Here \(f(X)/f(0)\in U_E^1\) by unequal valuations, and \(f(0)=N_{K/F}\beta\).

We apply Lemma~\ref{calcs:C1.1} with its extra row on the direct side. The basis \(1,\beta,H,\beta H\) has chain grades \(0,-m,-2m,-3m\), distinct modulo four. Thus for \(1+Y\in U^b\),
\(v_F(Y_{ij})\ge (b+m(i-j))/4.\)
This is an exact description, by the distinct grades. The first vector fixed by an upper unipotent forces any field multiplier in the intersection with \(J\) into \(U_K^b\). The Whittaker function on \(N_4J\) with prescribed left and right characters is therefore well-defined. In the direct integral the fixed last row has the same consequence: if \(e_4^t M_a=e_4^t(1+Y)\), \(Y\in\frP^b\), evaluate the difference on \((a-1)^{-1}\beta H\) when \(a\ne1\) to get \(v_K(a-1)\ge b\).

Put \(r=\lceil b/4\rceil,\ L_i=\lceil(b+im)/4\rceil\). The direct lower-triangular quotient representatives have diagonal entries \(a,d\in U_F^r\), lower entry \(l\in\pp^{L_1}\); the extra row lies in \(\pp^{L_2}\oplus\pp^{L_1}\). Indeed the third row gives those two bounds directly. In the inverse upper multiplier, entry \(23\) has valuation \(\ge(b-m)/4\), so multiplication by the extra row does not change the required second-row bounds. Eliminate the upper test entry on the left. The entries \(13,12\) then have bounds \((b-2m)/4,(b-m)/4\), giving the first diagonal condition. Conversely the representatives lie in \(U^b\). The extra row pairs trivially and the two top-block characters cancel. In test coordinates the lower entry has valuation \(\ge L_1-\lceil t\rceil\) after weighting. For integral \(t\) both this and \(r\) are at least \(\lfloor t/2\rfloor+1\) since \(m\ge4t+1\). For \(t=s-1/2\) they are at least \(\lfloor s/2\rfloor,\lceil s/2\rceil\), respectively, by \(m\ge4s-1\), giving the chain ordinary character. For depth zero use a finite cuspidal Whittaker vector; \(f(G)/f(0)\) is a first congruence element since \(\Tr_{K/F}\beta^{-1}\in\pp_F\).

In the dual integral the same block multiplication by \(H\) as in the cited chart translates by \(-f(G)(I+v_1 E_{12})\), \(v_1=2p+\Tr\beta\). The diagonal quartic argument fixes the first vector, leaving precisely the same lower test cell. The upper extraction changes \(d\) to \(d'=d-lv_1\), still in \(U_F^r\). In the combined exponent of that chart use \(v(v_1)\ge-D,\ v(v_0)\ge-2D\), where \(v_0+v_1\beta\) is the coefficient of \(H\) in \(H^2\). These follow by polynomial division and the bounds on the elementary coefficients. The term \((v_0-pv_1)l(1-(ad)^{-1})\) has valuation at least \(2b/4-D>0\). The remaining error is
\begin{equation*}
\fitmath{.987\linewidth}{v_1\big((1/a-1)+(d-1)+(a/d'-1)-lv_1/(ad)\big).}
\end{equation*}
The bracket has order at least \(2r\) by expansion at the identity: the linear terms, including those from \(d'=d-lv_1\), cancel. Thus the error has positive order. The remaining exponent is \(2v_1\). The functional-equation sign cancels the central minus in \(-f(G)\). The determinant valuation of the translation is \(-2m\), and \(L_1+L_2=m+1\) by the ceilings, so at the centre its absolute factor \(q^{-m}\) cancels the direct-row volume \(q^{1-L_1-L_2}\) in the quotient. This proves \eqref{eq:calculation-30}.

For the arithmetic comparison let \(\mathcal C=K\otimes_F E\), unramified or split over \(K\), with each component tamely ramified of index \(e'=4/e(E/F)\) over \(E\). We use the norm lifts to this algebra. Compare \((\Xi\nu)_{\mathcal C}\theta_{\mathcal C}\) with \((\Xi\nu)_{\mathcal C}\) on \(U_{\mathcal C}^b\). The test character is linear there with coefficient \(-X\): trace lands in grade \(\lceil b/e'\rceil>\lfloor e(E/F)t/2\rfloor\), and the higher norm terms have grade \(\ge\lceil 2b/e'\rceil>e(E/F)t\). The dual cosets have endpoints \(\beta-X,\beta\), both of valuation \(-m\), with the same subgroup. Induction divides the required factor by \(w(V)w(V\eta)\), \(\eta=\omega_{E/F}\). The quotient is
\(\Xi(H/\beta^2)^{-1}\theta(f(X))^{-1}\psi_{\mathcal C}(-X).\)
Here \(H/\beta^2\) is principal, and \(w(V\eta)/w(V)=\eta(f(0))^{-1}\). This gives exactly \eqref{eq:calculation-30} by the rank-two central and principal-unit identities.

\proofstep{4}{Quadratic tests above \(D\)}\hypertarget{proofstep:421633}{} Suppose now that \(t>D\).  We use the scaled notation of Proposition~\ref{calcs:B1.6}, replacing \(L\) by \(K\), \(\ell=\lceil t\rceil,\ \alpha=\pi^\ell\beta\), and now \(f,g,X\) scaled accordingly. The answer is
\begin{equation}\label{eq:calculation-31}
\fitmath{.86\linewidth}{\frac{w_\ell(\Pi\times\tau)}{w_\ell(\tau)^4}
 =\Xi(g(\alpha))^{-1}\lambda_\tau(f(X)/X^4)^{-1}
                        \phi_\ell(2\Tr_{K/F}\alpha).}
\end{equation}
The comparison with the spherical reference \(Z^4\) in Proposition~\ref{calcs:B1.6} applies with the following changes to the valuation checks. At integral \(t=h\), \(d=4h-m>0\), and the monomial basis in \(\alpha\) has chain grades \(0,d,2d,3d\). The upper Whittaker character agrees on the intersection also in the weighted bases since the first vector is 1 and the Hessenberg simple-root coefficients are \(1,1,1\) or \(1,\pi,1\). The lower factor at level \(\lceil h/2\rceil\) shifts the physical chain by at least \(4\lceil h/2\rceil\ge b\). Thus the raw-vector trace law and upper projection used there hold. As \(v_F([Z^i]f)\ge\lceil(4-i)d/4\rceil\), the residue polynomial is \(Z^4\) and the even middle-digit correction is identical to the reference. The endpoint \(g(\alpha)\) is a unit, and \(f(X)/X^4\) principal. The test projection, including a scalar-leading test, is unchanged.

For \(t=a-1/2>D\), \(d=4a-m\ge3\). In \(1,Z,Z^2/\pi,Z^3/\pi\) the grades are \(0,d,2d-4,3d-4\). They need not be increasing. In the auxiliary chain with weights \(0,1,0,1\), the last column of \(A\) is
\((-f_0/\pi,-f_1/\pi,-f_2,-f_3)^t\); the same coefficient bound gives \(A\in\frP_{\rm aux}^1\). For the lower factor at auxiliary level \(a\), diagonal changes have physical depth at least \(4\lceil a/2\rceil\), entries \(21,43,41\) at least \(4\lfloor a/2\rfloor+d\), entries \(31,42\) at least \(4\lceil a/2\rceil+2d-4\), and entry \(32\) at least \(4\lceil(a+1)/2\rceil+d-4\). Every bound is \(\ge b=(4a-d+1)/2\), including \(d=3\). Thus the physical lower factor acts by the required ordinary character. The chain calculation and the \(\omega_\Pi(\pi)^{-1}\) correction in Proposition~\ref{calcs:B1.6} apply, since \(g(\alpha)/\pi\) is a field unit and \(f(X)/X^4\) is principal. This proves \eqref{eq:calculation-31} compactly.

For the arithmetic side compare \(V\otimes T\) with \(V_0\otimes T\), whose factor is \(w_\ell(T)^4\) by strict tame stability. On \(\mathcal C\) use \(k=2t\in\mathbf Z,\ k+1\) for the residual and initial levels. The lifted test of depth \(4t\) has coefficient \(-X\) for \(\phi_{\ell,\mathcal C}\) on \(U_{\mathcal C}^{k+1}\), by trace and norm as above with \(k+1\) in place of \(b\); this includes a scalar-leading test. The lift of \(\Xi\) has coefficient \(\alpha\) already on \(U_{\mathcal C}^k\), since \(k\ge b\) and \(\mathcal C/K\) is unramified or split. The additive conductor exponent is \(4\ell+1\); the endpoints \(\alpha-X,-X\) both have valuation \(4\ell-4t\). Their residual integrands agree, including the common tame character \(\nu_{\mathcal C}\), which is trivial on the endpoint ratio. Taking the two norms and the extra trace gives \eqref{eq:calculation-31}, as claimed.

The arithmetic tensor has slope \(\max(t,D)\), always unequal here. The same unramified variation as in
Proposition~\ref{calcs:B1.6} gives the compact conductor
\(8(1+\max(t,D))\), since both Euler factors and their duals
are one. Determinants give additive scaling, and multiplicativity supplies generic quadratic tests. The scalar conductor computation proves minimality and shows how to extend to full scalar orbits: a scalar below \(D\) makes exactly the character change described above, and a scalar above \(D\) cannot preserve minimality. This proves the signed correspondence and its inverse throughout odd minimum Swan.
\end{proof}

\begin{proposition}[Half-integral depth with nonrational leading square]\label{calcs:B1.10}\label{calc:308j}
In odd residue characteristic, let \(K/F\) have ramification and residue degrees two. Quartic types of half-integral depth whose normalized leading square lies in \(k_2\setminus k\) correspond bijectively to Weil inductions from \(K\) after the tame rank-two correction over the unramified quadratic subfield. This correspondence preserves determinants and all scalar and quadratic factors, and extends to scalar twists.
\end{proposition}
\begin{proof}
Write \(K_0/F\) for the unramified quadratic extension and \(K/K_0\) for a ramified quadratic extension. Set \(m=2b-1>0,\ D=m/2,\ v_K(\beta)=-m\) and assume
\begin{equation*}
\fitmath{.987\linewidth}{u=\overline{\pi^m\beta^2}\in k_2\setminus k.}
\end{equation*}
We use \(\Xi,\Lambda,J,\Pi\) as in Proposition~\ref{calc:308i}, now on the period-two ideal chain with ordinary group \(U^b\). Then \(\Pi\) matches
\begin{equation*}
\fitmath{.987\linewidth}{V=\Ind_{K/F}(\Xi\nu),\qquad
 \nu|_{K_0^\times}=\omega_{K/K_0},\quad
 \nu|_{U_K^1}=1,\quad \nu(\beta)=\lambda_{K/K_0}(\psi_{K_0}).}
\end{equation*}
The character exists uniquely: \(\beta\) generates the order-two quotient, and modulo principal units \(\beta^2=-N_{K/K_0}\beta\), so the square condition is epsilon duality. In particular the residue character of \(\nu\) is the quadratic character of \(k_2^\times\). By induction in stages \(\det V_0=1\) for \(V_0=\Ind_{K/F}\nu\), and \(\lambda_{K/F}(\psi)=\lambda_{K/K_0}(\psi_{K_0})\) since the unramified quadratic constant is squared. The scalar proof of Proposition~\ref{calcs:B1.9} applies with \(2\) in place of \(4\) for the ramification index: low scalars linearize on \(U^b\), high ones use \(U^{h+1},U^h\). In particular \(\det V=\Xi|_{F^\times}\).

\proofstep{1}{Quadratic tests}\hypertarget{proofstep:427358}{}  The signed formulas \eqref{eq:calculation-30}, \eqref{eq:calculation-31} hold, using \eqref{eq:calculation-30} for every \(t\le D\), including equality, after transferring scalar parts. Here are the changes. In the low chart \(1,\beta,H,\beta H\) the four grades \(0,-m,-2m,-3m\) now come in two pairs modulo two. Put \(w=\overline{\pi^m X^2}\) at equality and \(w=0\) at smaller depth. The equal test is ramified, with \(w\in k^\times\), since an element of odd valuation in a tame ramified quadratic has normalized square in the ground residue field. The leading normalized residue of \(H=g(\beta)\) is \(u-w\): for the linear term of \(g\) use \(v_F(\Tr X)\ge-(m-1)/2\). The two vectors of each grade class give independent residues since \(u-w\notin k\). Consequently the entry description and the first-vector and last-row arguments in Proposition~\ref{calcs:B1.9} hold with denominator two. The bounds are now \(r=\lceil b/2\rceil,\ L_i=\lceil(b+im)/2\rceil\). At the equal ramified test \(s=b\), \(L_1-s=\lfloor b/2\rfloor\); at lower ramified and lower unramified tests the same bounds again put the lower matrix in the ordinary subgroup. The exponent errors have valuation at least \(b-D>0\), and \(L_1+L_2=2m+1\) matches the determinant valuation \(-4m\). The endpoint \(f(X)\) acts scalarly also at equality since the ramified compact type is a character. This proves the compact \eqref{eq:calculation-30}.

The arithmetic comparison on \(\mathcal C=K\otimes_F E\) uses the same two Tate shells as in Proposition~\ref{calcs:B1.9}, now with \(e'=2/e(E/F)\) over \(E\). At equality both endpoints still have valuation \(-m\) in every component, since their normalized squares are disjoint. One extra factor in the quotient must be kept, \(\nu(H/\beta^2)^{-1}\). The four leading conjugates of \(\beta\) consist of two opposite pairs over the two embeddings of \(K_0\). Thus
\begin{equation*}
\fitmath{.987\linewidth}{\overline{H/\beta^2}=1-w/u,\qquad
 \overline{f(X)/f(0)}=N_{k_2/k}(1-w/u).}
\end{equation*}
At equality choose a ground unit \(r\) with residue \(N_{k_2/k}(1-w/u)\). Then \(\nu(H/\beta^2)=\eta(r)\) for \(\eta=\omega_{E/F}\), since the latter is quadratic on residue units at the ramified test. The factor \(\eta(f(0))^{-1}\) from \(w(V\eta)/w(V)\) therefore completes the test correction to \(\eta(f(0)r)^{-1}\). This gives exactly the field value required in \eqref{eq:calculation-30} since \(f(X)/(f(0)r)\) is principal in \(E\). At lower depths take \(r=1\). Then \(\nu(H/\beta^2)=\eta(r)=1\), retaining the factor \(\eta(f(0))^{-1}\).

For \(t>D\) use the higher charts of Step~4 of Proposition~\ref{calcs:B1.9}. In integral depth \(h\), the grades of the powers of \(\alpha=\pi^h\beta\) are \(0,d,2d,3d\) with \(d=2h-m>0\). The lower part reaches depth \(2\lceil h/2\rceil\ge b\). In half-integral depth \(a-1/2>D\) the divided basis has grades \(0,d,2d-2,3d-2\), \(d=2a-m\ge3\). At auxiliary grade \(a\) with weights \(0,1,0,1\), the respective physical lower bounds on the diagonal changes, entries \(21,43,41\), entries \(31,42\), and entry \(32\) are
\[
 2\lceil a/2\rceil,\quad 2\lfloor a/2\rfloor+d,\quad
 2\lceil a/2\rceil+2d-2,\quad
 2\lceil(a+1)/2\rceil+d-2 .
\]
Each is at least \(b=a-(d-1)/2\), including \(d=3\). The residue independence of the paired powers follows from \(u\notin k\). This gives the same middle-digit comparison, ordinary projections and endpoint correction. For the arithmetic verification the level of the lifted test is \(2t\); take initial and residual levels \(\lfloor t\rfloor+1,\lceil t\rceil\) on \(\mathcal C\), with \(\lceil t\rceil\ge b\). The endpoints have valuation \(2\ell-2t\) and the additive conductor exponent is \(2\ell+1\), so the cancellation proving \eqref{eq:calculation-31} applies unchanged. At equality the tensor is pure of the common positive slope by the two distinct squared digits. The determinant powers in the low integral and the comparison at higher depth give conductor \(8(1+\max(t,D))\). Euler factors, scaling and generic tests follow as in Proposition~\ref{calcs:B1.9}.

\proofstep{2}{Recovery of the quartic field label}\hypertarget{proofstep:431341}{}  This gives a bijection on the displayed family modulo field conjugacy. A common tame normal closure, unramified over \(K\), separates the four top characters by their opposite signs and the two squared digits \(u,u^q\). Thus the Weil stabilizer recovers \(K\) and its character, and the formula for \(\nu\) is independent of the lift of the ordinary coefficient. For compact intertwining use the lattice-coset argument of Proposition~\ref{calcs:B1.9}. To check the complementary inversion in this setting, choose \(\rho^2\in K_0\) for a uniformizer of \(K\), and replace \(\beta\) to leading order by \(\beta_0=c\rho^{-m}\) with a Teichm\"uller unit \(c\in K_0\). Decompose the endomorphisms into \(K_0\)-linear and residue-Frobenius-semilinear summands. The projections preserve chain ideals, as is seen by averaging conjugation by the Teichm\"uller units of \(K_0\). On the first summand \(\Ad_{\beta_0}\) is an involution with fixed algebra \(K\), so its complement has eigenvalue \(-1\). On the semilinear summand its square is multiplication by \(\beta_0^2/(\beta_0^2)^\sigma\), whose residue \(u/u^q\) differs from one. Thus \(1-\Ad_{\beta_0}\) has the required integral inverse on the complement, and the same convergent conjugations apply. Each resulting field coefficient still generates \(K\), by the odd valuation and nonscalar normalized square. This proves the claimed inverse, also after common scalar twists. No conclusion for a rational normalized square is used.
\end{proof}

\begin{proposition}[Reduction to the two repeated quadratic strata]\label{calcs:B1.11}\label{calc:308k}
In odd residue characteristic, every positive-depth scalar-minimal quartic input outside the regular quartic and odd-Swan families has repeated quadratic leading data of one of two kinds: integral depth over an unramified quadratic base, or half-integral depth with rational normalized square. The reduction identifies the corresponding arithmetic tensor conductors. The signed compact comparison on these two strata requires the subsequent calculations.
\end{proposition}
\begin{proof}
Normalize by a scalar twist of least conductor. By Proposition~\ref{calc:308i} only positive integral and half-integral depths remain after the odd-Swan and depth-zero cases. Write \(D=m/e\) in lowest terms, \(e=1,2\). We continue with additive conductor ideal \(\pp_F\).

\proofstep{1}{Compact reduction by lattice weights}\hypertarget{proofstep:433910}{}  We use the same local depth-conductor formulas as in Proposition~\ref{calcs:B1.9}. At a point of depth \(D\) with deeper invariants, round each weight down to a multiple of \(1/e\). A matrix entry strictly above \(D\) for the new weights was strictly above \(D\) before rounding, since the new grades are discrete multiples of \(1/e\) and the grading error is strictly smaller than \(1/e\). Thus there are still deeper invariants. Rebase by powers of \(\pi\) and denote the new integral chain weights by \(w_i\in\{0,\ldots,e-1\}\), using the grade \(e v_F(y_{ij})+w_i-w_j\). Write \(\frP^l\) for grade at least \(l\), \(U^l=1+\frP^l\) for \(l>0\). Choose an occurring character of \(U^m/U^{m+1}\), with coefficient \(\beta\) in \(\frP^{-m}/\frP^{1-m}\) under the trace pairing. The dual of \(\frP^l\) is \(\frP^{1-l}\) entrywise. Let \(A\) be the graded action of \(\beta\) and \(B\) that of \(\pi^m\beta^e\) on the direct sum of the \(e\) residue layers. We identify layers differing by a period using \(\pi\), so \(A\) is homogeneous of degree \(-m\) modulo \(e\) and \(B=A^e\).

First \(B\) is primary, meaning its characteristic polynomial has just one irreducible factor. Here is a direct proof of the splitting obstruction. If it has coprime primary parts, group these into two nonempty sums. Their idempotents are homogeneous of degree zero and commute with \(A\). In lifted adapted bases write \(V=V_1\oplus V_2\); we may lift \(\beta\) block diagonally. Write \(N\) for the upper rectangular unipotent and \(\overline N\) for its opposite. The commutator with \(A\) on maps between the two graded summands is invertible: any intertwiner also intertwines their coprime \(B\)'s. In particular this is an isomorphism from each off-block grade \(r\) onto grade \(r-m\), by homogeneity.

There is a nonzero vector of the chosen character fixed by \(N\cap U^1\). Indeed \(N\cap U^1\) preserves the character space, is abelian, and the character is trivial on \(N\cap U^m\). Descend through \(l=m-1,\ldots,1\), taking an eigenvector fixed at the next higher grade. Conjugation of its action by \(1+Y\in\overline N\cap U^{m-l}\) changes the grade \(l\) eigencharacter by the pairing with \([\beta,Y]\), up to a sign. This follows by taking the commutator modulo \(U^{m+1}\) with \(1+X\in N\cap U^l\), which leaves \(1\pm[X,Y]\). The preceding isomorphism and trace pairing give every character of the grade. This operation preserves the prescribed \(U^m\)-character and the already fixed higher grades. Denote the resulting vector by \(v\).

Choose a smooth dual functional of opposite \(U^m\)-character with value one at \(v\), by compact averaging. Its coefficient at \(n=\left(\begin{smallmatrix}I&Z\\0&I\end{smallmatrix}\right)\in N\) can be nonzero only if the ordinary coset and its \(n\)-conjugate intersect, by the lattice-duality argument of Proposition~\ref{calcs:B1.9}. Thus \(Y'=nYn^{-1}\) for two elements of \(\beta+\frP^{1-m}\). Take a polynomial over \(\OO_F\) inducing the first primary projector on \(B\), and evaluate at \(\pi^m Y^e,\pi^m(Y')^e\), obtaining \(P,P'\) both congruent to \(\diag(I,0)\) modulo \(\frP^1\). From \(P'n=nP\) we get
\(P'_{11}Z-ZP_{22}=P_{12}-P'_{12}.\)
The operator on the left is the identity modulo operators raising the grade, whence \(Z\in\frP^1\). Thus the coefficient on \(N\) is one on \(N\cap U^1\) and vanishes outside. Its integral cannot vanish on any larger compact open subgroup. This contradicts vanishing of the proper Jacquet module: a vector in the span of the differences \(\Pi(n)w-w\) has zero average over every sufficiently large compact subgroup of \(N\).

If \(B\) is nilpotent then \(A\) is nilpotent. Choose homogeneous bases along the kernel filtration of \(A\), so all nonzero character entries form an acyclic graph. The perturbation of Proposition~\ref{calcs:B1.9} contradicts minimal depth. At \(e=1\) a nonzero linear primary factor is excluded as well: twist by the ground character canceling that eigenvalue on \(U_F^m\). The surviving coefficient is nilpotent, giving a strictly smaller depth and conductor.

For \(e=1\) this leaves an irreducible quartic or the square of an irreducible quadratic. For \(e=2\), invertibility of \(B\) gives two layers of dimension two, with conjugate actions of \(B\). Each layer has either an irreducible quadratic or a rational eigenvalue of multiplicity two. In the two irreducible cases just listed (quartic for \(e=1\), quadratic per layer for \(e=2\)), the regular types of Proposition~\ref{calc:308g}, Proposition~\ref{calc:308h}, Proposition~\ref{calc:308j} exhaust the representations. In fact choose an occurring ordinary extension at level \(\lfloor m/2\rfloor+1\) by abelianness modulo \(U^{m+1}\) and lift its coefficient. Its degree-zero normalized \(e\)-th power has irreducible action on one layer. A polynomial of degree at most three in the lift has a nonzero invertible leading map unless all coefficients vanish: terms of the same smallest grade combine into a polynomial of degree \(<4/e\) in that normalized power, times an invertible shift. Consequently the lift generates a field of degree four, with valuation the chain shift and residue degree \(4/e\). For odd \(m\) its multiplicative group preserves the eigenspace and supplies the field eigencharacter as in Proposition~\ref{calcs:B1.9}. For even \(m\) necessarily \(e=1\), and the field times \(U^{m/2}\) preserves the ordinary eigenspace; take an irreducible constituent there and use Proposition~\ref{calcs:B1.7}. In each case compact induction recovers the source.

The primary polynomial is intrinsic: two occurring characters at the same depth intertwine after translation by irreducibility. For an element of the intersecting cosets, the characteristic polynomial of its \(\pi^m\)-scaled \(e\)-th power reduces to that of \(B\) in either chain, since an endomorphism preserving a chain has block triangular reduction on a lattice with those diagonal layers. For the remaining cases the data are therefore a quadratic orbit in \(k_2\setminus k\) if \(e=1\), and a repeated nonzero rational square digit \(u\in k^\times\) if \(e=2\), allowing nonsemisimple leading matrices. The latter determines the ramified quadratic field \(F(\sqrt{\pi\widetilde u})\) for any unit lift \(\widetilde u\).

\proofstep{2}{Weil reduction by top inertia characters}\hypertarget{proofstep:440308}{}  Let \(D\) now be the least positive break on the scalar orbit of an irreducible rank-four Weil representation. Its characters on the last upper quotient form one orbit of size \(d\mid4\). The stabilizer of one character is \(W_E\), with \(E/F\) tame since wild inertia centralizes the top quotient. On the corresponding isotypic space the determinant restricts to the \((4/d)\)-th power of that character. As this integer is prime to the residue characteristic, taking a suitable integral power of the determinant gives a character \(\mu\) of \(E^\times\) agreeing on the top quotient. In particular \(e(E/F)D\) is integral. Size one is impossible by scalar minimality.

To identify the inertia index, work over a finite tame Galois overfield \(M\) containing the conjugates and enlarge unramifiedly so there is a uniformizer \(\rho\) with \(\rho^a=\pi,\ a=e(M/F)\). The norm lift of the character on the top unit quotient over \(M\) has frequency \(\rho^{-aD}c\) with nonzero residue \(c\), by tame trace duality. The top unit character detects the top Galois character here by local reciprocity and tame upper numbering. Inertia multiplies \(c\) by all \(e\)-th roots of unity, since its action on \(\rho\) ranges over the \(a\)-th roots; a Frobenius lift fixing \(\rho\) acts by residue Frobenius. Hence \(e(E/F)=e\) and the orbit of \(c^e\) has length \(d/e\). For \(d=4\) this is exactly the regular case above. For \(d=2\) one obtains the same quadratic base field \(E\) and the parameter
\[
 V=\Ind_{E/F}(\mu S),\qquad \Sw_E\mu=m,\qquad
 \dim S=2,\qquad \operatorname{depth}_E S<m,
\]
where \(S\) is irreducible.
Here \(\mu\) must have distinct conjugate top characters. The isotypic space twisted by \(\mu^{-1}\) gives \(S\). Conversely the two distinct top characters give irreducibility and recover these data up to field conjugacy and \((\mu,S)\mapsto(\mu\kappa,S\kappa^{-1})\) with \(\Sw\kappa<m\). Scalar minimality follows because at integral depth the orbit is nonscalar and at half-integral depth no ground character has the same break.

\proofstep{3}{Signed transfer targets over the quadratic field}\hypertarget{proofstep:442496}{}  Put \(\eta=\omega_{E/F}\), \(\psi_E=\psi\circ\Tr_{E/F}\), and use \(\chi_E=\chi\circ N_{E/F}\). The construction in \S\ref{app:B2} must identify a compact quartic with these rank-two data in both directions and give central character \(\det(\mu S)|_{F^\times}\). The signed targets for every scalar \(\chi\) and irreducible quadratic \(T\) are
\begin{equation*}
\fitmath{.987\linewidth}{\gamma_F(s,V\chi,\psi)=\eta(-1)\gamma_E(s,\mu S\chi_E,\psi_E),\qquad
 \gamma_F(s,V\otimes T,\psi)=
                 \gamma_E(s,\mu S\otimes T|_{W_E},\psi_E).}
\end{equation*}
Indeed the induction constants are \(\lambda_{E/F}^2=\eta(-1)\) and \(\lambda_{E/F}^4=1\). A test with an inverse top character at the same break must itself be induced from \(E\), since its orbit already has size two. For that test put \(T=\Ind_{E/F}(\mu^{-1}\zeta)\) with \(\Sw_E\zeta<m\), and let \(\sigma\) be the nonidentity field automorphism. The second target becomes
\begin{equation*}
\fitmath{.987\linewidth}{\gamma_E(s,S\zeta,\psi_E)\,
     \gamma_E(s,S(\mu/\mu^\sigma)\zeta^\sigma,\psi_E).}
\end{equation*}
Only the first factor can drop in depth; the second has break \(m\). The exact ground conductor is \(4v_F(\mathfrak d_{E/F})+f(E/F)(a_E(S\zeta)+2+2m)\), where \(\mathfrak d\) is the discriminant ideal. At a disjoint or unequal top the tensor break is \(\max(D,\operatorname{depth}T)\). These identities are arithmetic targets, not a proof of the compact signed transfer. In particular the previous dyadic normalizations on repeated quadratic data cannot simply be substituted in odd residue characteristic.
\end{proof}

\subsection{Comparison of the two quadratic levels}\label{app:B2}

Here the first coefficient has quadratic centralizer. The inverse retains the character of the centralizer field, including its value at a prime element. The two parities of the outer level are distinguished before the final orbit calculation.

\begin{lemma}[Normalized action at even quadratic outer level]\label{calcs:B2.1}\label{calc:255dm}
For an unramified quadratic base in odd residue characteristic and an even outer level with scalar quadratic leading character, the Heisenberg model has a normalized action of the inner stabilizer. Given a common inner summand, this action identifies the compact scalar integral with the rank-two integral over the quadratic base, including its individual sign. The assertion at this stage is conditional on the common summand.
\end{lemma}
\begin{proof}
Let \(K/F\) be unramified quadratic, with residue fields \(k_2/k\) of odd characteristic, \(q=|k|\), involution bar, and trace pullback of a level-one additive character. Write \(\psi\) for its nontrivial character on \(k\). Identify
\begin{equation*}
\fitmath{.987\linewidth}{\mathrm{End}_F(K^2)=M_2(K)\oplus M_2(K)\sigma,\qquad
 \sigma(v)=\bar v .}
\end{equation*}
This is also an integral direct sum, by reduction to the two independent residue field automorphisms. Let \(r\ge1,\ \beta\in\varpi^{-2r}M_2(\OO_K)\) with reduction \(\varpi^{2r}\beta\bmod\varpi=aI,\ a\in k_2\setminus k\). Put \(U_F^j(4)=1+\varpi^j M_4(\OO_F)\) and similarly \(U_K^j(2)\). Suppose \(\Pi\) is supercuspidal and let \(S\ne0\) be its eigenspace on \(U_F^{r+1}(4)\) for \(1+Y\mapsto\psi_F(\tr_F(\beta Y))\). In matrix expressions \(\tr_F\) means the trace on the four-dimensional \(F\)-space.

\proofstep{1}{Heisenberg normalization}\hypertarget{proofstep:445942}{}  For \(X,Y\in V=M_2(k_2)\) put
\begin{equation*}
\fitmath{.987\linewidth}{E_b(X,Y)=\Tr_{k_2/k}\tr(b X\bar Y),\quad
 \omega=E_a-E_a^t,\quad
 D(X)=\psi(E_a(X,X)/2)\Pi(1+\varpi^r\widetilde X\sigma)|_S .}
\end{equation*}
The formula is independent of lifts, since every antilinear endomorphism has zero \(F\)-trace. Multiplication on the grade gives the cocycle \(\psi(E_a(X,Y))\) before normalization, hence
\(D(X)D(Y)=\psi(\omega(X,Y)/2)D(X+Y)\). The commutator pairing is perfect because \(a-\bar a\ne0\). Consequently \(S=\mathcal H\otimes M\) with \(D\) acting on the unique \(q^4\)-dimensional Heisenberg space \(\mathcal H\) (equivalently the twisted group algebra is central simple by the perfect pairing). The group \(\GL_2(k_2)\) acts symplectically by \(gX\bar g^{-1}\).

\proofstep{2}{Parity normalization and the Weil trace}\hypertarget{proofstep:446768}{}  We use the parity-normalized Weil action of Proposition~\ref{calcs:B1.7} on the present symplectic space. Its construction there by determinants of the two parity spaces uses only the Weyl relations. It commutes with orthogonal direct sums in the tensor product sense because the parity dimension difference is one. Its restriction \(W\) along \(j:X\mapsto jX\bar j^{-1}\) has determinant one. Indeed the determinant character of \(\GL_2(k_2)\) is determined by \(\diag(b,1)\), by elementary generation of \(\SL_2(k_2)\) and the fact that elementary unipotents are commutators. On the pair of off-diagonal spaces this is a Levi action, whose permutation sign cancels the Levi character in the determinant since \(q^2\) is odd. On the two orthogonal diagonal planes one action is trivial and the other is multiplication by \(b/\bar b\). The determinant of the Weil action on a plane has \(p\)-power order by generation of \(\SL_2(k)\) by unipotents, so is trivial on this prime-to-\(p\) element, even at \(q=3\). This proves the assertion. The normalization is unique since a scalar character has order dividing \(q^2-1\), coprime to the representation dimension \(q^4\). Ground scalars act trivially.

For \(b=a+d\), \(d\in k\), the exact weighted identity is
\begin{equation}\label{eq:calculation-32}
\fitmath{.86\linewidth}{q^{-4}\sum_{X\in V}\psi(E_b(X,X)/2)D(-X)=W(bI).}
\end{equation}
We prove the trace identity also for \(b=(a+d)I+R\),
\(R^2=0\), for later use in the Jordan case. The implementer for \(s:X\mapsto bX\bar b^{-1}\) has trace one. To see this, put \(b\) in upper triangular form by conjugation over \(k_2\), and choose \(h\in k_2\) with \(h\bar h=-1\). Then
\(k_2E_{12}+\{\diag(c,hc):c\in k_2\}\)
is a stable Lagrangian for \(\omega_a\), by the trace formula for the form. On its two successive \(k_2\)-lines the multiplier is \((a+d)/(\bar a+d)\), of norm one and different from one. The Levi determinant over \(k\) is therefore one and the dual Lagrangian quotient has no fixed vector. In the function model the only diagonal contribution to the trace is the value at zero, which is one by the Levi and shear formulas. This trace computation is in the scalar model. It also applies
after transport by any \(T_Z\) commuting with \(s\).

To see why this trace fixes the entire operator, average \(D(sx)D(-x)\) over all \(x\) with weight \(q^{-4}\). This sum intertwines by translation and has trace one since \(s-1\) is invertible. On writing \(-X=(s-1)x\) the cocycle is \(\psi(-\omega_a(sx,x)/2)=\psi(E_b(X,X)/2)\) in the scalar case. This proves
\eqref{eq:calculation-32}. To use the argument in the Jordan
case it remains to check the transported form and the commutation
with \(T_Z\).

\proofstep{3}{Application to all scalar twists}\hypertarget{proofstep:449679}{}  Let \(J_0\) be the centralizer-side subgroup of \(K^\times\GL_2(\OO_K)\) stabilizing the given character on \(U_F^{r+1}(4)\) (no requirement to centralize \(\beta\) exactly). It acts on \(S\) as \(W(\bar g_0)\otimes\rho(g)\), where \(\bar g_0\) here denotes reduction after removing a central power of \(\varpi\). Indeed conjugation on the antilinear operators gives exactly the residue action. This defines a genuine multiplicity representation \(\rho\). If a supercuspidal \(\pi_2\) of \(\GL_2(K)\) contains a common irreducible \(J_0\)-summand with \(\rho\), then for every scalar \(\mu\) of \(F\)
\begin{equation}\label{eq:calculation-33}
\fitmath{.86\linewidth}{\varepsilon_F(\Pi\mu,\psi_F)
            =\varepsilon_K(\pi_2(\mu\circ N_{K/F}),\psi_K).}
\end{equation}
In particular there is no sign to insert in this outer calculation. For a Weil-side induction the additional quadratic induction constant is squared and equals one for this unramified base.

For the proof let \(h\) be a linearization coefficient of \(\mu\) of break \(b_0\), with \(h=0\) for tame or unramified twists. For \(b_0\le2r\) use the Godement--Jacquet calculation with \(U_F^{r+1}(4)\), so \(B=\beta+h\) has normalized reduction \(bI\), \(b=a+\overline{\varpi^{2r}h}\) (bar here means reduction). The transformed integral is on \(B U_F^r(4)\), with weight \(q^{-8}\) per grade element since \(|\det B|^2=q^{16r}\) and the self-dual volume of \(\varpi^{r+1}M_4(\OO_F)\) is \(q^{-16r-8}\). Split that grade into \(C+X\sigma\) with \(C,X\in M_2(k_2)\). Factoring the two principal units contributes only an antilinear cross term in degree \(2r\), trivial for both the compact and determinant characters. The outer trace is zero, while
\begin{equation*}
\fitmath{.987\linewidth}{\det_F(1+\varpi^r\widetilde X\sigma)\equiv
  1-\varpi^{2r}\Tr_{K/F}\tr(\widetilde X\overline{\widetilde X})/2
       \pmod{\pp_F^{2r+1}}.}
\end{equation*}
Together with the inverse compact operator, this gives precisely \eqref{eq:calculation-32} as the normalized outer sum. It cancels the \(W(bI)^{-1}\) from \(\Pi(B^{-1})\). The inner sum has weight \(q^{-4}\), exactly the weight for \(\GL_2(K)\) at residue cardinality \(q^2\). All inner traces and determinants are trace and norm transfers, and \(B,U_K^r(2)\subset J_0\) in the sense that \(B\in J_0\) and the group is contained in \(J_0\). On the common summand this is the inner integral, proving \eqref{eq:calculation-33}.

For \(b_0>2r\) use the group at grade \(\lfloor b_0/2\rfloor+1\). The remaining deviations start at \(\lceil b_0/2\rceil\ge r+1\), so the compact action removes the \(\beta\)-phase on both sides. Divide each integral by the determinant-character integral at \(h\), retaining its quadratic term when \(b_0\) is even. The two resulting operators agree: \(B\in J_0\) acts with ground-scalar reduction, hence with \(W=1\), and the terms at \(B/h\) and \(\beta\) agree by norm and trace. The denominators \(\varepsilon_F(\mu)^4\) and \(\varepsilon_K(\mu\circ N_{K/F})^2\) agree by unramified quadratic induction and the unramified twist formula. This proves \eqref{eq:calculation-33} in the remaining range.

This proves the normalized action and scalar transfer given the common summand. It does not establish that every proposed inner representation has that summand, the comparison for a general rank-two test, or exhaustion.
\end{proof}

\begin{proposition}[Inversion at an elliptic inner grade]\label{calcs:B2.2}\label{calc:255do}
In the setting of Lemma~\ref{calcs:B2.1}, suppose the inner coefficient has an elliptic regular leading term at a grade strictly above half the outer level. The compact transfer is then a bijection on the irreducible representations containing the indicated ordinary characters. These representations are supercuspidal; central restrictions and all scalar factors agree.
\end{proposition}
\begin{proof}
We apply Lemma~\ref{calc:255dm}, and suppose
\begin{equation*}
\fitmath{.987\linewidth}{Z_0=\varpi^{2r}\beta=a_0I+\varpi^{s}A,\qquad
 1\le s=2r-t<r,\qquad A\in M_2(\OO_K),}
\end{equation*}
where \(a_0\) lifts \(a\) and the reduction of \(A\) is elliptic regular over \(k_2\). Thus the inner grade \(t\) is strictly above \(r\). Write \(H_4=U_F^{r+1}(4), H_2=U_K^{r+1}(2)\), with characters \(\chi_4,\chi_2\) given by \(\beta\) as in Lemma~\ref{calcs:B2.1}. In this family there is a bijection of all irreducible representations containing the indicated characters on the two sides, with no common-summand hypothesis left to verify. They are supercuspidal. It preserves the restriction of the central character to \(F^\times\) and gives \eqref{eq:calculation-33}. This is the compact transfer to the inner rank two, before the Weil induction step.

\proofstep{1}{Intertwining of the compact types}\hypertarget{proofstep:454519}{}  Let \(J_4\) be the stabilizer of \(\chi_4\) in \(F^\times\GL_4(\OO_F)\), and use \(J_0\) of Lemma~\ref{calcs:B2.1} for the inner stabilizer. Any intertwiner in the full group gives an intersection of the two conjugate additive cosets \(\beta+\varpi^{-r}M_4(\OO_F)\). Indeed agreement on the intersection of the principal units means that the difference annihilates the intersection of the two defining lattices, whose dual is the sum of their duals. For \(B\) in both cosets set \(Z=\varpi^{2r}B\). If \(P\) is the minimal polynomial of \(a_0/F\), both \(Z\) and \(\varpi^{-s}P(Z)\) preserve the original and the transported lattice. On the first lattice they reduce to \(aI\) and \(P'(a)\bar A\) (here \(\bar A\) denotes reduction). Indeed the perturbation in \(Z\) has grade \(r>s\). These two reductions generate the field of cardinality \(q^4\), acting irreducibly. Scale the transported lattice into the original one with nonzero reduction. Its image must be the whole reduction, so the two lattices coincide after scaling. The intertwiner is therefore in \(J_4\). The corresponding argument over \(K\) uses \(\varpi^{-s}(Z-a_0I)\) and gives exactly \(J_0\).

\proofstep{2}{The two inducing representations}\hypertarget{proofstep:455729}{}  Put
\(N=\{1+\varpi^r X\sigma:X\in M_2(\OO_K)\}\, H_4.\)
This is a group since \(2r\ge r+1\), normalized by \(J_0\). One has \(J_4=J_0 N,\ J_0\cap N=H_2\). Indeed commutation with \(Z_0\) modulo \(\varpi^r\) forces the antilinear component into grade \(r\), by successive reduction using \(a-\bar a\ne0\). The linear component is then invertible and lies in the inner stabilizer, after the common central scaling. The group \(N\) has a unique irreducible representation \(\eta\) over \(\chi_4\) by the perfect Heisenberg pairing in Lemma~\ref{calcs:B2.1}. For every irreducible representation \(\rho\) of \(J_0\) over \(\chi_2\), the corresponding representation of \(J_4\) is
\(jn\longmapsto W(\bar j_0)\eta(n)\otimes\rho(j).\)
It is well-defined: on \(H_2\) the Weil action is trivial and both \(\rho,\eta\) act by \(\chi_2\). The exact conjugation relation of Lemma~\ref{calcs:B2.1} proves multiplicativity. Conversely take the multiplicity space of \(\eta\) and divide the \(J_0\)-action by \(W\) as in Lemma~\ref{calcs:B2.1}. This recovers \(\rho\) and proves irreducibility in both directions. Scalars of \(F^\times\) have trivial Weil action.

\proofstep{3}{Exhaustion and independence of presentation}\hypertarget{proofstep:456929}{}  Compactly induce from the two stabilizers. The character eigenspace in either induction is supported on the stabilizer by the intertwining calculation, hence equals the inducing representation. Any nonzero submodule meets it by translating a nonzero value to the identity and averaging with the character. It then contains the inducing representation and generates the induction. Compact support modulo the centre gives supercuspidality. Conversely an irreducible representation containing the character has an irreducible stabilizer summand there by compactness modulo centre and the central character. Reciprocity gives the induction just constructed. The character eigenspace proves uniqueness.

To compare different presentations, first compare the leading characteristic polynomials of a common element in the dual cosets, normalized at the larger outer level. Different outer levels would give invertible and zero reductions. At equal outer level align the residue roots by the
\(K/F\) involution. The scalar lifts need not yet coincide.
In either lattice conjugate the common scaled element \(Z\)
by a matrix in \(U_F^r(4)\) to make it \(K\)-linear.
Indeed its antilinear part starts in grade \(r\), and
commutation with the leading scalar on each antilinear
grade is invertible since \(a-\bar a\ne0\). The successive
corrections converge and preserve the characters. In both
lattices \(Z^{q^{2i}}\) now tends to the same constant
root lift, since after division by that lift the matrix
belongs to the first principal subgroup. The corrected
change of lattice is therefore \(K\)-linear.
Put \(Z'=Z-\frac12\tr_K(Z)I\). On the two lattices
\(Z'\) has respective depths \(s_1,s_2\) with elliptic
reduction after division by the corresponding power.
Thus \(\varpi^{-\min(s_1,s_2)}Z'\) preserves both lattices.
Scaling the other lattice into one with elliptic reduction
and using irreducibility on its residue space gives homothety
as above. This forces \(s_1=s_2\), and the linear change
identifies the inner characters. The tensor construction is equivariant for that linear change of lattice by the conjugation law for \(W\). Thus the only field-label ambiguity is simultaneous conjugation over \(F\). No assertion about all inner levels or signed quadratic tests is used here.
\end{proof}

\begin{proposition}[Scalar transfer at shallow inner levels]\label{calcs:B2.3}\label{calc:255ed}
In the setting of Lemma~\ref{calcs:B2.1}, let the outer ordinary coefficient be scalar over the quadratic base. Every inner compact type of level at most half the outer level, including a depth-zero cuspidal type, gives an irreducible supercuspidal quartic representation. The construction preserves the central restriction and all scalar factors, and recovers the inner class up to the quadratic involution. This assertion concerns the image of these types.
\end{proposition}
\begin{proof}
Continue Lemma~\ref{calc:255dm}, Proposition~\ref{calc:255do} with \(Z_0=\varpi^{2r}\beta=a_0I\), \(\bar a_0=a\notin k\). Here the entire \(J_0=K^\times\GL_2(\OO_K)\) stabilizes \(\chi_2\), and \(J_4=J_0N\) with the same intersection \(H_2\) as before. For every irreducible \(J_0\)-representation \(\rho\) over \(\chi_2\) giving an irreducible compact induction \(\pi_2\) to \(G_0=\GL_2(K)\), form
\begin{equation*}
\fitmath{.987\linewidth}{\tau(jn)=W(\bar j_0)\eta(n)\otimes\rho(j),\qquad
 \Pi={\rm c\!-\!Ind}_{J_4}^{\GL_4(F)}\tau .}
\end{equation*}
Then \(\Pi\) is irreducible supercuspidal, with the central restriction and all scalar signs of Lemma~\ref{calcs:B2.1}. Its isomorphism class recovers \(\pi_2\) up to the simultaneous involution. This gives an inverse on the resulting family with one compact presentation fixed per inner class.

\proofstep{1}{Reduction to a diagonal}\hypertarget{proofstep:460193}{}  Intertwining of two such types implies intertwining of the \(H_4\)-characters. The dual cosets as in Proposition~\ref{calcs:B2.2} give a common matrix, and its characteristic polynomial after scaling again determines the level and the leading root up to conjugacy. Align the roots. In each chart the scaled matrix is \(a_0I+O(\varpi^r)\). Conjugation by \(U_F^r(4)\subset J_4\) puts it into \(M_2(K)\). Indeed the commutator with \(a_0I\) on the antilinear grade is multiplication up to sign by \(a_0-\bar a_0\), a unit, so eliminate one grade at a time and take the convergent product. Powers \(q^{2n}\) of the resulting matrix converge to the Teichm\"uller lift of \(a\) times the identity, by factoring that scalar and taking powers of a principal unit. Consequently the corrected intertwiner centralizes \(K\). Comparing the two \(K\)-traces modulo \(\varpi^r\) now identifies \(a_0\bmod\varpi^r\), since 2 is a unit. We can use the same scalar coefficient throughout. Cartan decomposition reduces the intertwiner to \(g=\diag(\varpi^d,1)\) with \(d\ge0\).

\proofstep{2}{The outer multiplicity on a noncentral double coset}\hypertarget{proofstep:461297}{}  Write
\begin{equation*}
\fitmath{.987\linewidth}{\tau_2(x)T=T\tau_1(g^{-1}xg)
 \quad(x\in J_4\cap gJ_4g^{-1}).}
\end{equation*}
For \(d>0\) let \(V_+=k_2 E_{12},\ V_-=k_2 E_{21}\) in \(V\), and let \(V_0\) be the diagonal subspace. The first two spaces are isotropic, paired perfectly with one another and orthogonal to \(V_0\). Let \(P_\pm\) be the averages of \(D\) on them. Taking lower antilinear entries at grade \(r\) puts their conjugates at \(r+d\), where the antilinear character is trivial. Taking upper ones at \(r+d\) interchanges the roles. The quadratic correction on either off-diagonal line is trivial. Hence \(T=P_-TP_+\), with identities on the inner factors understood. Diagonal antilinear entries commute with \(g\), so \(T\) intertwines the \(D(V_0)\) actions. Each \(P_\pm\mathcal H\) has dimension \(q^2\) by the traces of \(D\), and is irreducible for \(V_0\) by perfectness there. Also \(P_+P_-P_+=q^{-2}P_+\), by the pairing on the two lines. Schur's lemma therefore gives
\(T=P_-P_+\otimes A .\)
For \(x\in J_0\cap gJ_0g^{-1}\), remove a common central power of \(\varpi\). The two reductions are lower and upper triangular respectively with the same diagonal. The diagonal action of \(W\) commutes with both projections. A lower unipotent preserves \(V_-\) and acts identically on \(V_-^\perp/V_-\), so its action on \(P_-\mathcal H\) is scalar by the preceding irreducibility. This scalar is an additive character of \(k_2\) invariant under every nonzero dilation by diagonal conjugation. It is trivial. The same argument applies to the upper unipotent on \(P_+\mathcal H\). Cancelling the nonzero outer map proves that \(A\) intertwines \(\rho_1,\rho_2\) on the inner double coset. At \(d=0\) use the irreducibility of \(\eta\) directly.

\proofstep{3}{Irreducibility and recovery of the inner representation}\hypertarget{proofstep:463128}{}  For self-intertwining, irreducibility of the inner compact induction excludes \(d>0\) by the compact induction endomorphism formula. The outer type thus intertwines only in \(J_4\). Its isotypic projection in the induction has image exactly the inducing space by the same double-coset calculation. Any nonzero submodule has nonzero projection after translation, as is seen by evaluation at 1. This proves irreducibility, and compact support modulo centre gives supercuspidality. The type supplies the common summand for Lemma~\ref{calcs:B2.1}. An equivalence for two outer inductions forces an inner intertwiner by the argument above and hence an equivalence of the inner inductions. This proves the asserted recovery.

In particular take an unramified inner quadratic field \(L/K\) and the inner compact types used in Lemma~\ref{calc:308l}, Proposition~\ref{calc:308o}, now with inner level \(0\le t\le r\) and outer scalar \(\mu\) of level \(2r\) on \(K\) with coefficient \(\beta\). Twist the inner type by \(\mu\circ\det_K\) and induce it first to \(J_0\). Its subgroup is contained there with finite index since \(L/K\) is unramified. Induction in stages and irreducibility of the inner supercuspidal imply irreducibility of this intermediate representation. The untwisted type kills \(H_2\) since \(r+1>t\), including for the inflated Green type at zero. The twist on \(H_2\) is exactly \(\chi_2\). This proves the claim at every such level, including \(t=r\). For the remaining shallow types one must allow an inducing
group that moves the vertex of \(J_0\). We give the deduction
from the Hecke calculation below. In a basis adapted to the
ramified inner chain, with radical \(\mathfrak P_L\), we have
\[
 \varpi^{r+1}M_2(\OO_K)\subset\mathfrak P_L^{2r+1}.
\]
A minimal ramified inner coefficient has chain order
\(-s\) with \(s\le 2r\). This subgroup of increments is
ordinary and its product with the coefficient lies in the
radical, whose trace is in \(\pp_K\). Thus \(H_2\) fixes
the untwisted inducing space at the identity coset.
A scalar translate still of depth at most \(r\) preserves
these invariants: its twisting character has depth at most
\(r\), since a strictly deeper character would dominate.
This also applies to scalar translates in the preceding
unramified case. After twisting by \(\mu\circ\det_K\)
these vectors have character \(\chi_2\).

Now apply the simple-module bijection and the compact support
criterion of Proposition~\ref{calcs:B2.5} to this occurrence.
They give the irreducible supercuspidal image and recover
the inner representation for the chosen root. Its multiplicity
action gives the common summand, so
Lemma~\ref{calcs:B2.1} applies. There is no dependence on
the present deduction in that argument: the Hecke calculation
uses only the double cosets and the outer intertwining maps
of Steps 1 and 2, and agreement with the induction of Step 3
is checked afterwards.
\end{proof}

\begin{proposition}[Hecke algebras for a scalar inner character]\label{calcs:B2.4}\label{calc:255er}
For the scalar-inner-character setting of Proposition~\ref{calcs:B2.3}, the inner Hecke algebra and the outer Heisenberg Hecke algebra are isomorphic. The isomorphism preserves support and the involution, with both compact subgroups assigned volume one. No induction hypothesis on the inner representation is required.
\end{proposition}
\begin{proof}
We use Steps 1 and 2 of the proof of
Proposition~\ref{calc:255ed}, with \(\beta=\varpi^{-2r}a_0 I\). Put \(G=\GL_4(F),\ G_0=\GL_2(K),\ J_0=K^\times\GL_2(\OO_K)\). We prove the support-preserving isomorphism
\begin{equation}\label{eq:calculation-34}
\fitmath{.86\linewidth}{\mathcal H(G_0,H_2,\chi_2)\ \simeq\
                            \mathcal H(G,N,\eta).}
\end{equation}
Functions transform by the specified representation on left and right. Each compact subgroup has volume one in its ambient group. No hypothesis on induction from \(J_0\) is needed.

\proofstep{1}{Matching inner and outer double cosets}\hypertarget{proofstep:465816}{}  For \(g\in G_0\) let \(f_g\) be supported on \(H_2gH_2\) with value 1 at \(g\). These all exist since \(\chi_2\) extends by a determinant character (extend the ordinary law on \(1+\pp_K^{r+1}\) to \(K^\times\)). All outer support lies in \(NG_0N\) by the dual-coset and Teichm\"uller argument of Proposition~\ref{calcs:B2.3}, since its correcting elements lie in \(U_F^r(4)\subset J_0N\), and \(J_0\) normalizes \(N\). Also \(NgN\cap G_0=H_2gH_2\). Indeed in \(x n_2=n_1g\), with \(x,g\) linear and \(n_i\in N\), compare the linear parts, which for \(n_i\) belong to \(H_2\).

Put \(a=\diag(\varpi,1)\) in this section. The matching functions \(F_g\), supported on \(NgN\), are specified by
\begin{equation*}
\fitmath{.987\linewidth}{F_j(j)=W(\bar j_0)\quad(j\in J_0),\qquad
 F_{a^d}(a^d)=q^{1-d}K_*,\qquad K_*=qP_-P_+
                       \quad(d>0).}
\end{equation*}
Here \(K_*^*K_*=P_+,\ K_*K_*^*=P_-,\ K_*^2=K_*/q\). For \(d>0\) the intertwiner must lie on the displayed line by the off-diagonal and diagonal arguments of Proposition~\ref{calcs:B2.3}. For sufficiency write \(R=\varpi^{r+1}\OO_K+\varpi^r\OO_K\sigma\), so \(N=1+M_2(R)\). For \(N\cap a^d N a^{-d}\) the upper entry is in \(\varpi^dR\) and the other bounds are unchanged. Triangular elimination over \(\mathrm{End}_F(K)\) gives the two unipotent factors with these bounds and the diagonal factor with entries in \(1+R\). On the diagonal antilinear entries \(K_*\) commutes with the action. For the lower and upper entries the conditions are precisely the two projection identities. The ordinary characters agree on the intersection since \(a\) commutes with \(\beta\). This proves sufficiency.

We use \(F_{j_1a^dj_2}=F_{j_1}*F_{a^d}*F_{j_2}\). Two Cartan presentations differ by an element \(j\in J_0\cap a^d J_0a^{-d}\); after common central scaling the two reductions are lower and upper triangular with the same diagonal. Thus \(W(\bar j_0)K_*=K_*W(\overline{a^{-d}ja^d}_0)\) by Proposition~\ref{calcs:B2.3}. At distance zero use the representation law. Under changing \(g\) to \(h_1 g h_2\), \(h_i\in H_2\), both functions rescale by \(\chi_2(h_1 h_2)^{-1}\). This defines the linear bijection \(f_g\mapsto F_g\).

\proofstep{2}{Aligned products}\hypertarget{proofstep:468058}{}  Multiplication by \(J_0\)-functions is respected by construction. For \(d,e>0\), \(Na^dNa^e N=Na^{d+e}N\) by upper-diagonal-lower factorization of the middle \(N\), moving upper factors to the left and lower ones to the right. The right coset counts for powers \(d\) are \(q^{4d}\) outside and \(q^{2d}\) inside by the respective upper-entry bounds. They multiply with the distances, so at \(a^{d+e}\) only one right coset contributes to convolution. Its value outside is \(q^{2-d-e}K_*^2=q^{1-d-e}K_*\), as required, and inside it is 1.

\proofstep{3}{Opposite directions}\hypertarget{proofstep:468624}{}  Put \(x_z=1+\varpi^r\widetilde z E_{21}\) for \(z\in k_2\). We claim
\begin{equation}\label{eq:calculation-35}
\fitmath{.86\linewidth}{f_a*f_{a^{-1}}=q^2\sum_z f_{x_z},\qquad
 F_a*F_{a^{-1}}=q^2\sum_z F_{x_z}.}
\end{equation}
Inside, the possible support follows by conjugating \(H_2\) by \(a\). Outside, \(aNa^{-1}\) consists of integral invertible matrices even for \(r=1\), as only the lower entry loses a grade. For an element of this subgroup contributing to the support, its antilinear part must be divisible by \(\varpi^r\), since it lies in \(N\GL_2(\OO_K)N\) by the support theorem. The linear part differs from \(H_2\) only in the lower grade \(r\). Factoring off \(x_z\) therefore leaves \(N\), and these cosets are distinct by the intersection result.

The coordinate interchange \(w\) takes \(a\) to \(\varpi a^{-1}\), hence \(F_{a^{-1}}(a^{-1})=K_*^*\). At \(x_z\) the contribution for the right coset \(naN\) is
\(\eta(n)K_*K_*^*\eta(n)^{-1}\):
indeed \(a^{-1}x_z a\in H_2\) has trivial character and \(x_z\) normalizes \(N\) with trivial action on \(\eta\). The integral is \(q^4\) times the probability average of the conjugates of \(P_-\) over \(N\). The average is \(q^{-2}I\) by irreducibility and the ranks \(q^2,q^4\). Inside the \(q^2\) contributions are all 1. This proves \eqref{eq:calculation-35}.

\proofstep{4}{Reduction of all convolution products}\hypertarget{proofstep:469994}{}  Reduce words in \(J_0,a\) since \(waw=\varpi a^{-1}\). In \(a j a^e\) with \(e>0\), remove central scaling from \(j\). For unit bottom right entry decompose \(j\) into upper unipotent, diagonal and lower unipotent, moving the upper through \(a\) to the left and the lower through \(a^e\) to the right. Combine positive powers. Otherwise \(jw\) is upper triangular modulo \(\varpi\), so \(a(jw)a^{-1}\in J_0\). Move this factor out and reduce \(awa\) by \eqref{eq:calculation-35} and interchange. This shortens the word. All reductions coincide on both sides, proving \eqref{eq:calculation-34}. The involution by inversion and adjoint is respected by the same interchange identity. As a check the squared norm with normalized matrix trace is \(q^{4d}q^{2-2d}q^{-2}=q^{2d}\) for \(d>0\), the inner coset volume.
\end{proof}

\begin{proposition}[Exhaustion of the scalar inner component]\label{calcs:B2.5}\label{calc:255es}
In Proposition~\ref{calc:255er} there is a bijection of all irreducible smooth representations of \(G_0\) containing \(\chi_2\) on \(H_2\) and all those of \(G\) containing \(\chi_4\) on \(H_4\). Supercuspidality is equivalent on the two sides. The central character restricts correctly to \(F^\times\), and on the supercuspidal part all individual scalar comparisons \eqref{eq:calculation-33} hold. In particular this removes the presentation and image restrictions of Proposition~\ref{calc:255ed}. No unramified-inner-field assumption is needed for this statement.
\end{proposition}
\begin{proof}
\proofstep{1}{Hecke modules and multiplicity spaces}\hypertarget{proofstep:471547}{}  For Proposition~\ref{calcs:B2.4} use the multiplicity spaces
\begin{equation*}
\fitmath{.987\linewidth}{\mathrm{Hom}_{H_2}(\chi_2,\pi_2),\qquad
        \mathrm{Hom}_{N}(\eta,\Pi)}
\end{equation*}
as right modules, with
\begin{equation*}
\fitmath{.987\linewidth}{m\cdot F=\int_G\Pi(g)m F(g^{-1})\,dg}
\end{equation*}
and likewise inside. Containing \(\chi_4\) is equivalent to containing \(\eta\) by the unique Heisenberg representation over this \(H_4\)-character. For clarity, the simple-module assertion here is the elementary corner argument. For a compact open group and its irreducible representation take a rank-one matrix idempotent \(e\) in its convolution algebra by Schur orthogonality. For left group modules the opposite corner \((e\mathcal H(G)e)^{\mathrm{op}}\) identifies with the indicated matrix Hecke algebra acting on the right, by taking one matrix entry with the dimension factor, or equivalently acting on the compact induction by convolution. Explicitly, the compact induction represents the multiplicity functor by evaluation at the identity coset. An endomorphism is determined by its values on that coset's copy of the inducing space; evaluation at \(g\) gives the matrix kernel with the two covariance laws. Composition gives convolution and precomposition gives the displayed right action. The induction is the principal module of \(e\) by taking one column of the compact matrix algebra.

For a simple group module \(V\) with \(eV\ne0\), the corner module is simple since a nonzero vector generates and one can apply \(e\) again. Conversely induce a simple corner module by the principal module. The corner of the result is the original module and generates the induction. Every proper submodule is therefore killed by \(e\), so their sum is proper and the quotient by it is the unique simple quotient. This proves both directions, using the smooth convolution algebra with compact open local units. It proves the asserted bijection by \eqref{eq:calculation-34}.

\proofstep{2}{Compact support of coefficients}\hypertarget{proofstep:473565}{}  Here is a direct verification that a Hecke support calculation suffices for supercuspidality. In an irreducible admissible representation the isotypic space for the compact group is finite-dimensional, as is the dual isotypic space. They generate the representation and its smooth dual, respectively. For \(m\) in the multiplicity space and an equivariant projection \(p\) back to the compact model, the function \(B(g)=p\Pi(g)m\) has the two covariance laws. It vanishes outside the allowed double cosets. On each allowed coset it is proportional to the unique kernel there by Proposition~\ref{calcs:B2.4}. Integrating \(\tr(B(g)F(g^{-1}))\) against the adjoint kernel on the inverse coset detects this coefficient, since the integral on the kernel itself is its strictly positive squared norm. This is exactly \(\tr(p(m\cdot F))\). The same holds inside with scalar kernels. Thus the union of the supports of coefficients between these isotypic spaces is read off from the nonzero actions of the individual coset functions. Finiteness of the spaces lets us use the whole union. Compactness modulo the centre is equivalent to finitely many supporting cosets up to central translation. The two centres give the same finiteness test, since \(K^\times/F^\times\) is compact and Proposition~\ref{calcs:B2.4} respects central powers of \(\varpi\). Translating the generating spaces proves compactness modulo centre for all matrix coefficients on one side if and only if on the other. This proves preservation of supercuspidality by the local matrix-coefficient criterion.

\proofstep{3}{Normalized multiplicity action and scalar signs}\hypertarget{proofstep:475192}{}  On \(J_0\) the action on the outer multiplicity space is
\(m\cdot F_j=\Pi(j^{-1})m W(\bar j_0),\)
whereas on the inner space it is \(\pi_2(j^{-1})\). Thus after removing the normalized Weil action the two \(J_0\)-representations coincide. This gives central restriction since \(W\) is trivial on ground scalars, and supplies the common summand of Lemma~\ref{calcs:B2.1}, proving all its scalar signs. For the direct inductions of Step 3 in the proof of
Proposition~\ref{calcs:B2.3} the indicated \(J_0\)-summand
induces irreducibly, so reciprocity identifies the same
inner partner. The root choice across charts is handled by the first paragraph of the reduction in Proposition~\ref{calcs:B2.3}; after alignment, \(\beta\) modulo the character precision specifies the same algebra isomorphism. Conjugation by the nonidentity automorphism transports the whole construction, including the projections and the determinant-one normalization.

Equivalently, if \(\mu\) extends the ordinary scalar law on \(K\), the inner representations are exactly \((\mu\circ\det_K)\pi_0\) for \(\pi_0\) with nonzero \(U_K^{r+1}(2)\)-fixed vectors. This includes the ramified inner cases satisfying that explicit fixed-vector condition. The assertion makes no exhaustion claim for other \(H_4\)-characters, for a ramified outer base, or for signed tests of rank two.
\end{proof}

\begin{lemma}[Normalized action for a quadratic Jordan block]\label{calcs:B2.6}\label{calc:255et}
The normalized action at even quadratic outer level remains valid when the leading coefficient over the unramified quadratic base has a square-zero nilpotent part. The resulting Heisenberg models have the same normalization on every ordinary chart, including the scalar and nontrivial Jordan cases.
\end{lemma}
\begin{proof}
Keep \(K/F\) unramified quadratic of odd residue characteristic and outer level \(2r\) as in Lemma~\ref{calc:255dm}, but allow
\begin{equation*}
\fitmath{.987\linewidth}{Z=\overline{\varpi^{2r}\beta}=aI+R,\qquad
         a\in k_2\setminus k,\quad R^2=0 .}
\end{equation*}
A bar on an element already in \(k_2\) denotes the residue involution. On \(V=M_2(k_2)\) put
\begin{equation*}
\fitmath{.987\linewidth}{E_Z(X,Y)=\Tr_{k_2/k}\tr(Z X\bar Y),\qquad
 C_Z(X)=(ZX-X\bar Z)/(a-\bar a),\qquad
 T_Z=1+(C_Z-1)/2-(C_Z-1)^2/8 .}
\end{equation*}
The skew form \(\omega_Z=E_Z-E_Z^t\) is \(\omega_a(C_Z X,Y)\), by cyclicity and conjugation of the trace. The two nilpotent multiplications in \(C_Z-1\) commute and have square zero, so \((C_Z-1)^3=0\). The operator \(C_Z\) is self-adjoint for \(\omega_a\) by skew symmetry. Thus \(T_Z^2=C_Z\) and \(T_Z\) identifies \(\omega_Z\) with \(\omega_a\), including in characteristic three.

We use the same Heisenberg space for every \(Z\), with corrected operators \(D_Z(X)=D_a(T_Z X)\). As in Lemma~\ref{calcs:B2.1} the action on a raw antilinear unit is \(\psi(-E_Z(X,X)/2)D_Z(X)\), where \(\psi\) is the residue character. The law follows from the product of the two antilinear parts. For \(j\in\GL_2(k_2)\), the map \(X\mapsto j X\bar j^{-1}\) transports \(C_Z,T_Z\) by conjugacy to the corresponding operators for \(j Zj^{-1}\). Hence the same determinant-one \(W(j)\) of Lemma~\ref{calcs:B2.1} acts between the two models. If \(R\) is strictly lower triangular, \(T_Z\) fixes \(V_-\) pointwise and induces the identity on \(V_-^\perp/V_-\), since the two nilpotent multiplications take diagonal entries into \(V_-\). The analogous assertion holds for an upper \(R\).

For every \(b=Z+dI,\ d\in k\), the exact weighted operator is
\begin{equation}\label{eq:calculation-36}
\fitmath{.86\linewidth}{q^{-4}\sum_X\psi(E_b(X,X)/2)D_Z(-X)=W(b).}
\end{equation}
Indeed \(S:X\mapsto bX\bar b^{-1}\) has no nonzero fixed vector, since \(b\) and \(\bar b\) have disjoint spectra. It preserves \(E_b\), and \(E_b(x,Sx)=E_b(x,x)\) by cyclicity and residue trace. Thus \(E_b((S-1)x,(S-1)x)=-\omega_Z(Sx,x)\). The left side is the unitary intertwiner of Lemma~\ref{calcs:B2.1} with trace 1. The identification \(T_Z\) commutes with \(S\), since \(b\) commutes with \(Z\). Consequently the only scalar to check is \(\tr\, W(b)\).

The stable Lagrangian argument of Lemma~\ref{calcs:B2.1} gives this trace directly, proving \eqref{eq:calculation-36} for both possible nilpotent parts. In particular the normalization needed on all the charts is the same.
\end{proof}

\begin{proposition}[Transfer at integral quadratic primary level]\label{calcs:B2.7}\label{calc:255eu}
Let \(K/F\) be unramified quadratic in odd residue characteristic. At every positive integral level, the quadratic-primary component of \(\GL_4(F)\) corresponds bijectively to the matching primary component of \(\GL_2(K)\). The correspondence preserves supercuspidality and the restriction of the central character. On supercuspidal representations it preserves every individual scalar factor.
\end{proposition}
\begin{proof}
Let \(K/F\) be unramified quadratic and choose \(a\in k_2\setminus k\) up to the residue involution. Fix \(m=2r\) or \(2r-1\), \(r\ge1\), and write \(p=m+1-r\). We have a compact correspondence between the following irreducible smooth representations.

\noindent\(\bullet\)\enspace On \(\GL_2(K)\) require a character at grade \(m\) whose coefficient on the residue matrix algebra has characteristic polynomial \((X-a)^2\).

\noindent\(\bullet\)\enspace On \(\GL_4(F)\) require a character at grade \(m\) whose coefficient has characteristic polynomial \(((X-a)(X-\bar a))^2\).

Grade \(m\) here means the character on the standard principal subgroup trivial on grade \(m+1\), using the level-one additive character and raw matrix trace. These conditions concern occurrence, allowing a change of lattice. There is a bijection with the indicated root fixed on the inner side. It preserves supercuspidality in both directions, has the central restriction of Lemma~\ref{calc:255dm}, and on supercuspidals gives all individual scalar signs of \eqref{eq:calculation-33}. The inner field of a rank-two type need not be unramified. This gives the integral quadratic primary part of the compact transfer before rank-two signed comparisons.

\proofstep{1}{The system of characters}\hypertarget{proofstep:481444}{}  Index the charts by matrices \(Z\in M_2(\OO_K)/\varpi^r\) with reduction \(aI+R,\ R^2=0\). In either group use the character of the principal subgroup at grade \(p\) with coefficient \(\beta=\varpi^{-m}Z\). Denote the subgroups by \(H_2,H_4\). These characters are defined since \(2p>m\), with exactly the stated coefficient precision. In the outer group put \(N=H_4\) and use the character itself for odd \(m\); for even \(m\) use \(N,\eta_Z\) of Proposition~\ref{calc:255do}, Lemma~\ref{calc:255et}. On the inside use \(H_2,\chi_Z\).

These charts cover exactly the stated occurrences. Decompose the given isotypic space further under the abelian quotient from \(p\) through \(m\), using matrix trace duality. Outside, first identify the semisimple part of the top coefficient with the selected \(k_2\)-action: over the residue field it is obtained by raising to a sufficiently large power \(q^{2j}\), which kills the nilpotent part. The full reduction is then \(k_2\)-linear, with nilpotent part of square zero. Lift the basis and eliminate successively the higher antilinear components of the matrix by conjugation, as in Proposition~\ref{calc:255ed}. Indeed \(X\mapsto (aI+R)X-X(\bar a I+\bar R)\) is invertible by Lemma~\ref{calcs:B2.6}. This gives an indexed chart. Conversely all the displayed characters give the required top restrictions. In even level passing to \(\eta_Z\) loses no occurrences by the perfect pairing of Lemma~\ref{calcs:B2.6}.

\proofstep{2}{Hecke functions between charts}\hypertarget{proofstep:482942}{}  Take the matrix algebra of Hecke functions between the indexed compact representations, allowing the target and source indices \(Z_t,Z_s\) to differ; products are matrix convolution over the intermediate index. In either group the indices give pairwise distinct compact irreducibles. For \(g\in G_0\) the exact condition for an inner coset is
\begin{equation}\label{eq:calculation-37}
\fitmath{.86\linewidth}{(Z_t+\varpi^r M_2(\OO_K))\ \cap\
        g(Z_s+\varpi^r M_2(\OO_K))g^{-1}\ne\varnothing .}
\end{equation}
Indeed this is trace duality on the intersection of the two defining lattices, as in Proposition~\ref{calcs:B2.2}. A common matrix gives the equality of the characters on the intersection, and hence suffices. We use value 1 at \(g\).

Outer support again lies in \(NG_0N\). We apply the same dual-coset argument over \(F\), correcting the common matrix in each chart by grade \(r\) into the linear algebra. Powers \(q^{2j}\) then recover the Teichm\"uller scalar in both charts (a first such power makes the normalized matrix principal after removing that scalar). Thus the corrected intertwiner centralizes \(K\). The corrections belong to \(N\) at odd level and to \(U_K^r(2)N\) at even level; the linear factors preserve the index. For a linear \(g\) project a common matrix onto its linear component to obtain \eqref{eq:calculation-37}. The equality \(NgN\cap G_0=H_2gH_2\) still follows by comparing linear parts.

A \(J_0\) arrow transports the index by conjugation; use value \(W(\bar j_0)\) in even level and 1 in odd level. Write \(a_*=\diag(\varpi,1)\). For an admissible \(a_*^d,\ d>0\), use
\begin{equation*}
\fitmath{.987\linewidth}{q^{1-d}K_* \quad(m\text{ even}),\qquad
       q^{-d} \quad(m\text{ odd}).}
\end{equation*}
In the odd case \eqref{eq:calculation-37} already suffices on the whole intersection by inclusion of the common linear matrix into the full algebra. For even level \eqref{eq:calculation-37} implies that the target reduction is lower triangular and the source upper triangular with both diagonals \(a\). In the proof of Proposition~\ref{calc:255er} the off-diagonal projections are therefore the same by Lemma~\ref{calcs:B2.6}. On a diagonal antilinear entry the quadratic phase is unchanged, and \(T_Z\) on each side adds only a vector in the corresponding isotropic line, which is invisible on the invariant space. This gives exactly the same operator \(K_*\) up to scalar, and proves sufficiency. The ordinary intersection is covered by \eqref{eq:calculation-37}. The triangular argument for changing Cartan representatives is unchanged because the normalizer arrows all use the same \(W\) in the common model. This gives a linear basis correspondence, including the covariance under changing double-coset representatives.

\proofstep{3}{Multiplication of admissible Hecke functions}\hypertarget{proofstep:485783}{}  Every admissible diagonal of distance \(d\) factors through admissible unit steps. In \eqref{eq:calculation-37} take a common integral matrix \(B\) and use \(a_*^{-j}B a_*^j\) at the intermediate vertices. Each entry stays integral by monotonicity of off-diagonal orders. At strict interior vertices both off-diagonal entries vanish on reduction and the diagonal is \(aI\). For composable steps in the same direction the single-coset product of Proposition~\ref{calcs:B2.4} still holds, with exactly its matrix value in even level and the multiplicative scalar \(q^{-d}\) in odd level. In particular composability in this direction implies the required end coset is admissible.

For \(a_*,a_*^{-1}\) in that order with middle index \(Z_c\), the supporting cosets have representatives \(x_z=1+\varpi^{p-1}\widetilde z E_{21}\), by the integral lower-entry argument of Proposition~\ref{calcs:B2.4}, with the odd-level antilinear cutoff now \(p=r\). Both endpoint reductions are lower triangular with diagonal \(a\). In even level \(x_z\) preserves each endpoint index since \(p-1=r\). In odd level it also preserves each: \(E_{21}\) commutes with their lower triangular reductions, so the commutator of \(x_z\) with an endpoint matrix has order at least \(r\), including \(r=1\). Thus if the endpoints differ the product is zero in both groups. Otherwise at each \(x_z\) the coefficient on both sides is
\(q^2\,\chi_{Z_c}(a_*^{-1}x_z a_*).\)
This time the middle phase must be retained. Inside there are \(q^2\) contributions. Outside, in even level use the projection average in Proposition~\ref{calcs:B2.4}, with the endpoint action of \(x_z\) on the model trivial. In odd level the \(q^4\) contributions carry two factors \(q^{-1}\), and the endpoint character is invariant by \(x_z\). Interchange of coordinates and central scaling give the reverse direction. The word reduction of Proposition~\ref{calcs:B2.4} therefore works with indices transported by each normalizer arrow and with the indicated middle index at every change of direction. This proves the algebra isomorphism.

\proofstep{4}{Convolution at a change of index}\hypertarget{proofstep:487900}{}  For a linear diagonal of distance \(d\ge1\) the exact condition \eqref{eq:calculation-37}, in the positive direction, consists of congruence of the two diagonals, \(Z_{t,12}\equiv\varpi^d Z_{s,12}\) and \(Z_{s,21}\equiv\varpi^d Z_{t,21}\), all modulo \(\varpi^r\). These are transitive under addition of distances, including for nondiagonalizable reductions. In the factorization of one such arrow, each intermediate index is forced by propagation of the first off-diagonal entry from the source and the second from the target. This also proves that changes in the two normalizer factors of a Cartan decomposition introduce no hidden intermediate summation.

For the reverse product at \(x_z\), use representatives \(n a_*N\). Move \(a_*^{-1}x_z a_*\) to the left of the second kernel, contributing the middle character, and conjugate the endpoint \(n^{-1}\) by \(x_z\). Its endpoint action is unchanged since \(x_z\) preserves the coefficient to precision \(r\), and in even level its residue action on the antilinear model is the identity. The residual contribution in even level is therefore the conjugate of \(K_*K_*^*=P_-\) by the endpoint action of \(n\). Summing over the \(q^4\) cosets gives \(q^4(\operatorname{rank}P_-/q^4)I=q^2I\) by irreducibility. In odd level the two normalizing factors give \(q^4 q^{-2}=q^2\). With a ramified base the last calculation reads \(q^2q^{-1}=q\). All three computations retain the same middle character as inside. If the endpoints differ, any surviving term would give an intertwiner for a normalizer element fixing the target index, which forces equality. In the word reduction, after removing central scaling, a unit bottom-right entry permits upper-diagonal-lower factorization. Otherwise the lower-right entry of the middle matrix is zero on reduction, so multiplying it on the right by interchange makes it upper triangular on reduction and permits the inverse-step reduction. Thus the two elementary product laws suffice also for the indexed algebra.

\proofstep{5}{Hecke correspondence and scalar signs}\hypertarget{proofstep:489950}{}  We apply Proposition~\ref{calc:255es} to the direct sum of the compact models. Equivalently take the sum of one rank-one idempotent for each index. The same argument with matrix entries between pairs of summands detects all the supporting cosets, so it proves supercuspidality in both directions. The diagonal idempotents are identified. For each common index the normalizer arrows give the identical inner action on multiplicity spaces after removing \(W\) in even level, with trivial outer factor in odd level. In particular ground central characters agree. The two choices \(a,\bar a\) are exchanged by the field involution and simultaneous transport of the models, which respects the normalization by uniqueness in Lemma~\ref{calcs:B2.1}.

For the scalar integral take \(B=\beta+h\) with the scalar coefficient \(h\) of Lemma~\ref{calcs:B2.1}. For scalar break \(\le m\), the normalized reduction is \(b=(a+d)I+R\), invertible. Thus \(B\) is in the linear normalizer of this chart and commutes with \(\beta\). In even level the integral on the middle grade splits as in Lemma~\ref{calcs:B2.1}: the mixed antilinear terms have zero trace, and the only changed outer sum is \eqref{eq:calculation-36}. It cancels \(W(b)^{-1}\) exactly. In odd level localization on the ordinary subgroup gives just \(B H_4\) and \(B H_2\) respectively since \(m+1-p=p\). There is no middle sum; the outer determinant weight \(q^{8m}\) times the self-dual volume \(q^{8-16p}\) is one, and the inner weight is likewise one. The actions at \(B\) agree by the normalizer arrows, with scalar trace and determinant transferred by trace and norm. For higher break the deviations start at grade at least \(p\), and \(B\) has ground scalar reduction after scaling. The comparison to the pure determinant integral in Lemma~\ref{calcs:B2.1} applies verbatim. This proves \eqref{eq:calculation-33} in both parities. The argument uses neither rank-four LLC nor a previously established signed rank-two transfer for this row.
\end{proof}

\begin{proposition}[Transfer at repeated half-integral depth]\label{calcs:B2.8}\label{calc:255ev}
In odd residue characteristic, the repeated half-integral stratum with rational normalized square corresponds to the matching quadratic-primary component over the ramified quadratic base. The compact correspondence is bijective, preserves supercuspidality and the central restriction, and gives the individual scalar factors with the quadratic induction constant. The two orientations give conjugate inner representations.
\end{proposition}
\begin{proof}
Take the rational repeated square \(u\ne0\) of Proposition~\ref{calc:308k}, \(m=2r-1\), and \(K=F(\rho)\) with \(\rho^2=\varpi\widetilde u\), for a unit lift of \(u\). Write \(\eta=\omega_{K/F}\) here. Choose \(a\in k^\times\) with \(a^2=u^{m+1}\). The compact bijection, central restriction and preservation of supercuspidality in Proposition~\ref{calc:255eu} hold between this row and the rank-two representations over \(K\) with top coefficient \(\rho^{-m}Z\), where \(Z\bmod\rho=aI+R,\ R^2=0\). Either choice of \(a\) works, with the corresponding inner representations conjugate. Over a tame field with a square root of \(\varpi\), the normalized square of the leading frequency is \(a^2/u^m=u\), since the trace character is pulled back throughout. For supercuspidals the exact scalar formulas, with \(\psi_K=\psi_F\circ\Tr_{K/F}\), are
\begin{equation}\label{eq:calculation-38}
\fitmath{.86\linewidth}{\frac{\varepsilon_F(\Pi\mu,\psi_F)}
      {\varepsilon_K(\pi_2\mu_K,\psi_K)}
   =\begin{cases}1&h<m/2,\\ \eta(-1)&h>m/2,\end{cases}
 \qquad \mu_K=\mu\circ N_{K/F},\quad h=\Sw_F\mu .}
\end{equation}
\proofstep{1}{Period-two lattice charts}\hypertarget{proofstep:493663}{}  Give \(K^2\) the chain \(\rho^j\OO_K^2\). The \(F\)-endomorphisms of grade at least \(l\) are
\begin{equation*}
\fitmath{.987\linewidth}{\frP^l=M_2(\pp_K^l)\oplus M_2(\pp_K^l)\sigma .}
\end{equation*}
Indeed for an entry \(x+y\sigma\), test on \(1,\rho\) to bound \(x+y,x-y\), then use invertibility of 2. The two parts multiply with the usual involution. Both trace conductors are one since the different is first order, and the dual of \(\frP^l\) is \(\frP^{1-l}\).

The two layers have dimension two. In bases related by the period, a top coefficient gives two invertible layer maps. After scaling the square by \(\rho^{2m}\), their products have characteristic polynomial \((X-a^2)^2\). For a product \(a^2I+D\), its square root \(Z_0=aI+D/(2a)\) satisfies \(Z_0^2=a^2I+D\). In the layer coordinates using powers of \(\rho\) for the shifts, choose the second basis so that the first map is \(Z_0\); the other is then \(Z_0\) by the product identity. This makes the top coefficient linear in the displayed chain model. Extend the occurring character to \(1+\frP^r\) as in Proposition~\ref{calcs:B2.7}. Eliminate the antilinear part one grade at a time: the leading commutator, after the shift \(\rho^{-m}\), is up to sign \(X\mapsto Z_0 X+X Z_0\), invertible since \(2a\ne0\). This gives exactly the charts \(Z\bmod\pp_K^r\).

\proofstep{2}{Centralizer support and Hecke multiplication}\hypertarget{proofstep:495069}{}  For a common dual-coset matrix \(B\), in each chart conjugate it to a linear matrix by \(1+\frP^r\). The algebra generated over \(F\) by \(\rho^{2m}B^2\) contains the canonical square root reducing to the primary root with eigenvalue \(a\). Apply Newton iteration starting at a ground lift of \(a\): the initial square error is nilpotent modulo \(\rho\), so the first iteration makes it zero modulo \(\rho\), and the derivative stays a unit. This is the same limit in both charts because the iteration is rational over \(F\). In either linear chart it equals \(\rho^m B\), since these commuting roots have invertible sum. Thus \(B\) divided by this root is multiplication by \(\rho^{-m}\). As \(m\) is odd it generates \(K\), so the adjusted intertwiner centralizes \(K\).

The rest of the odd-level proof of Proposition~\ref{calcs:B2.7} now applies with the following explicit modifications. We use \(N=1+\frP^r,\ H_2=U_K^r(2)\). The linear part of an element of \(N\) belongs to \(H_2\); projection to it gives the same intersection of double cosets and dual-coset criterion \eqref{eq:calculation-37} there, with \(\rho\) replacing \(\varpi\). Here one scales the matrix by \(\rho^m\) after passing to the linear group. The unscaled inner and outer trace laws agree on the linear intersection and the outside one kills antilinear increments. The normalizer \(J_0\) transports indices and \(\rho I\) acts as a chain translation; it need not be central in the outside group. For \(\diag(\rho^d,1)\) the outer and inner coset counts are \(q^{2d},q^d\), since each linear and each antilinear entry gains \(d\) grades at the upper corner. Thus the outer function has value \(q^{-d/2}\). Triangular elimination and the intermediate linear matrices work as before. In the opposite product the supporting representatives are the lower linear shears of grade \(r-1\), which again commute with both lower triangular endpoint reductions at the required precision. The coefficient for equal endpoints is \(q\) times the middle phase in Proposition~\ref{calcs:B2.7}, and for different endpoints it is zero. The word reduction uses the normalizer arrow for \(\rho I\) in the interchange identity. The module and support proof of Proposition~\ref{calc:255es} applies since \(K^\times/F^\times\) is compact. This proves the stated compact conclusions, including exhaustion for both semisimple and nonsemisimple reductions.

\proofstep{3}{Scalar signs}\hypertarget{proofstep:497544}{}  Below \(m/2\) let \(C\) be the ground coefficient, zero for tame and unramified twists. The determinant character is ordinary on grade \(r\) at \(C\), since the trace has order at least \(\lceil r/2\rceil>h/2\) and the second and higher minors have order at least \(r>h\). For \(B=\beta+C\) the two localized integrals on the ordinary groups thus have weights
\(q^{4m} q^{4-8r}=1,\qquad q^{2m}q^{2-4r}=1 .\)
These use the self-dual volumes from the trace duality and the successive grade sizes \(q^8,q^4\). The element \(B\) is a linear normalizer preserving the chart, so the two actions agree. This proves the first case of \eqref{eq:calculation-38}.

Above \(m/2\) use the ordinary groups at grade \(h+1\), since \(C\) has \(K\)-order \(-2h\). The localized deviations have grade at least \(h\ge r\). In either integral parameterize by \(B(1+Y)\). The compact action removes the \(\beta\)-part of the phase on \(Y\), and the remaining deviation integral is exactly that of the pure determinant character at \(C\), including its quadratic term. The determinants of \(B,C\) have the same order in each group, so dividing by this pure integral leaves the same ratio in the two groups: the trace and the norm factors transfer, and \(B\) again acts by the same normalizer arrow. The pure factors are \(\varepsilon_F(\mu)^4\) and \(\varepsilon_K(\mu_K)^2\). By quadratic induction
\begin{equation*}
\fitmath{.987\linewidth}{\eta(-1)\varepsilon_K(\mu_K)^2
      =(\varepsilon_F(\mu)\varepsilon_F(\mu\eta))^2
      =\varepsilon_F(\mu)^4 ,}
\end{equation*}
using the tame multiplier \(\eta(C)^{-1}\) of square one. This proves \eqref{eq:calculation-38} also at the first upper grade \(h=r\).
\end{proof}

\begin{proposition}[Weil parameters for the repeated quadratic strata]\label{calcs:B2.9}\label{calc:255ew}
The transfers in Propositions~\ref{calcs:B2.7} and~\ref{calcs:B2.8}, followed by the local rank-two correspondence and the specified induction correction, give a two-sided construction on both repeated quadratic strata. This construction preserves determinants and all individual scalar factors and extends to the full scalar orbits. Its rank-two factors are compared in the subsequent propositions.
\end{proposition}
\begin{proof}
We apply Proposition~\ref{calc:308k} and the local rank-two construction with its scalar equivariance, central character, conductors and standard factors. Proposition~\ref{calc:255eu}, Proposition~\ref{calc:255ev} give a two-sided construction on both repeated quadratic rows of Proposition~\ref{calcs:B1.11}, including all inner levels and both inner ramification types, with determinant and all individual scalar comparisons. Here we give the precise choice for this assertion. The rank-two tests still have to be compared on this construction outside the already identified signed families.

Let \(K/F\) be the base of the corresponding row and \(\pi_2\) the inner supercuspidal recovered from \(\Pi\). Put
\begin{equation*}
\fitmath{.987\linewidth}{V(\Pi)=\Ind_{K/F}
                       \rec_{2,K}(\pi_2\,\xi_K).}
\end{equation*}
For \(K/F\) unramified put \(\xi_K=1\). For the ramified base choose a tame character whose restriction to the units is the residue quadratic character and whose value at the trace-zero uniformizer \(\rho\) satisfies
\(\xi_K(\rho)^2=\omega_{K/F}(-1).\)
Choose one square root at the selected leading root and transport it by conjugacy at the other. These choices are made once per row and leading orbit. One has \(\xi_K|_{F^\times}=\omega_{K/F}\) in the ramified case since \(N_{K/F}\rho=-\rho^2\), and \(\xi_K^2|_{F^\times}=1\) in both cases. The two ramified choices differ by the unramified quadratic character of \(K^\times\). The scalar assertions here do not distinguish them.

\proofstep{1}{Identification of the inner condition}\hypertarget{proofstep:501358}{}  Write \(\rho=\varpi\) in the unramified case and take any character \(\chi\) of \(K^\times\) with the selected scalar top digit \(a\) at level \(m\) for the trace character. The inner condition is exactly
\begin{equation*}
\fitmath{.987\linewidth}{\pi_2=(\chi\circ\det_K)\pi_0,\qquad
                            \operatorname{depth}_K\pi_0<m .}
\end{equation*}
Indeed subtracting \(aI\) leaves a nilpotent coefficient on \(U_K^m(2)/U_K^{m+1}(2)\), by determinant expansion. For a nilpotent coefficient choose a triangular basis. At most one root entry acts nontrivially on that grade. Give that entry weight difference \(-1/2\) and the opposite entry \(1/2\). The subgroup of depths strictly above \(m-1/4\) then requires the possibly nontrivial entry to have depth at least \(m+1\), both diagonals and the other entry at least \(m\). It fixes the vector. Conversely take a point and depth strictly below \(m\) giving deeper invariants. Rebase so its two weights differ by less than one. The subgroup of these invariants contains \(U_K^{m+1}(2)\), both diagonals and at least one full root at grade \(m\). Decomposing under the grade \(m\) abelian quotient produces a character with nilpotent coefficient. This proves the equivalence.

The local rank-two conductor formula therefore gives exactly the irreducible two-dimensional parameters \(\chi S\) with \(\mathrm{depth}_K S<m\), before or after the tame factor. To justify the identification of the top orbit in rank two, twisting off \(\chi\) lowers depth strictly, which by scalar equivariance and equality of conductors holds equally on the two sides. The conjugate top character is distinct: the residue involution changes \(a\) in Proposition~\ref{calcs:B2.7}, while the involution changes \(\rho^{-m}\) by a sign in Proposition~\ref{calcs:B2.8}. The argument of Proposition~\ref{calcs:B1.11} gives irreducibility, uniqueness of the unordered pair of top constituents and exhaustion on the Weil side. For the inverse select the constituent at the chosen root, invert rank two and untwist by \(\xi_K\), then apply the inverse compact transfer. The choice of \(\chi\) below its top digit plays no role. The primary polynomial at a fixed depth is intrinsic by the lattice argument of Proposition~\ref{calcs:B1.11}. Conjugacy of the two possible roots is part of the transfer, so this gives a bijection on isomorphism classes for the stated rule.

\proofstep{2}{Determinant and scalar signs}\hypertarget{proofstep:503808}{}  Quadratic induction in dimension two contributes the square of the permutation determinant, hence one. Central restriction in Proposition~\ref{calcs:B2.7}, Proposition~\ref{calcs:B2.8} and \(\xi_K^2|_{F^\times}=1\) give the claimed determinant. For an unramified base the squared induction constant is one, so use Proposition~\ref{calcs:B2.7}. In the ramified case the inner compact epsilon factor after twisting by \(\xi_K\) is multiplied by \(\xi_K(\det_K B)^{-1}\) at the relevant coefficient \(B\) of Proposition~\ref{calcs:B2.8}. Indeed the determinant of every deviation there is principal, and the ordinary localization is unchanged. At the lower scalar arguments \(\det_K B\) has order \(-2m\) and normalized residue \(a^2\). Above, its order is \(-4h\) with square normalized residue. The multipliers are consequently \(\omega_{K/F}(-1)\) below and 1 above. Including the squared induction constant \(\omega_{K/F}(-1)\) gives precisely \eqref{eq:calculation-38}. The determinant, depth and all standard factors agree, with trivial Euler factors on these irreducible representations and their scalar twists.

For comparison of the prescriptions when \(L/K\) is unramified quadratic inside a ramified base, \(\xi_K\circ N_{L/K}=\omega_{K/F}(-1)^{v_L}\epsilon_L\). Multiplication by this character takes the rank-two rectifiers of Lemma~\ref{calc:308l}, Proposition~\ref{calc:308h} and the depth-zero formula to the respective outer rectifiers of Proposition~\ref{calcs:B2.13}, Proposition~\ref{calc:308p}: the inner residue quadratic factor at positive even level cancels, the odd and zero levels retain the additional residue factor. This checks the label normalization; the compact identification with a specific previously signed presentation must also be made when invoking its rank-two tests.

\proofstep{3}{All scalar orbits}\hypertarget{proofstep:505650}{}  The compact transfer commutes with any ground twist of break \(h\le m/e(K/F)\) and the corresponding norm twist inside. To verify it on the Hecke correspondence, add the ordinary ground coefficient \(C\) of the twist to every matrix coefficient, taking zero for tame or unramified twists. On the ordinary groups this is precisely the determinant character. At an even unramified level the extra value on the antilinear unit \(1+\varpi^r X\sigma\) is
\begin{equation*}
\fitmath{.987\linewidth}{\psi\big(-E_{\bar c I}(X,X)/2\big),
                    \qquad \bar c=\overline{\varpi^{2r}C},}
\end{equation*}
by the second minor and the zero trace. This is exactly the change of raw action in Lemma~\ref{calc:255et}. The operators \(T_Z\), \(W\) and \(K_*\) do not change since the top shift is ground. On a linear coset representative the two determinant characters agree by norm, so twisting both Hecke actions preserves the matching of basis functions. This proves equivariance. In the unramified row the selected root can be translated with the twist; if the chosen representative of the translated orbit is the other root, use simultaneous conjugation. A ground shift cannot itself interchange \(a\) and \(\bar a\) in odd characteristic. The ramified leading digit never changes under these twists.

By the established scalar factors and the arithmetic slopes the minimum Swan is \(4m/e(K/F)\), unchanged in this range, and a higher twist gives \(4h\). Such a twist cannot carry a minimum representative to another minimum representative, since untwisting lowers the conductor. Thus extending by twists and undoing a minimizing twist in the inverse gives the bijection on the full scalar orbits. In particular the equalities of the standard factors needed here do not use a rank-four converse or any global comparison.
\end{proof}

\begin{proposition}[Compatibility of the odd-level constructions]\label{calcs:B2.10}\label{calc:255ex}
On the families of Lemma~\ref{calc:308l}--Proposition~\ref{calc:308p} the map of Proposition~\ref{calc:255ew} gives the same compact and arithmetic pair. Thus the signed rank-two comparisons there apply to the present map on those families.
\end{proposition}
\begin{proof}
Indeed write the outer level \(m=2b-1\) and the unramified inner quadratic field \(L/K\). Denote the inner level by \(t\). Use the inner types of Lemma~\ref{calcs:B2.11} for odd
\(t\) and Proposition~\ref{calc:308o} for even \(t\),
including zero, with the base now named \(K\).
The subgroup \(J_t\) of the inner compact construction is contained in \(J_0=K^\times\GL_2(\OO_K)\) and contains \(H_2=U_K^b(2)\). On \(H_2\) its representation twisted by \(\mu\circ\det_K\) acts by the character at \(H=a+\beta\), since \(b\ge\lfloor t/2\rfloor+1\).
At zero the inflated finite representation is trivial there,
and the integral \(\beta\) contributes no trace character. This identifies the chart of Proposition~\ref{calc:255eu} or Proposition~\ref{calc:255ev}, and \(J_t\) stabilizes it because this action is scalar and \(H_2\) is normal in \(J_0\).

In both base fields the outer representation in
Lemma~\ref{calcs:B2.11} and Propositions~\ref{calcs:B2.12}--\ref{calcs:B2.15}
is induced from \(J_t H_4\), with \(H_4\) at the same grade \(b\) in the applicable chain. On \(H_4\) it has precisely the chart character, and on \(J_t\) its action is the twisted inner compact representation by the formula using the linear part. In this odd outer level the normalizer arrows have value 1. Thus the corresponding inner character space under the Hecke bijection contains this \(J_t\)-representation, by restricting the common multiplicity action to \(J_t\). Its compact induction inside is irreducible, so reciprocity gives the same inner partner. This step does not require that the entire \(J_0\) stabilize the chart.

For the unramified base the rank-two inner Weil labels already have the outer prescription: the odd case contributes \((-1)^{v_L}\), the positive even case has also the residue quadratic factor, and in the zero case \((-1)^{v_L}\Xi_0=\theta\). For a ramified base the extra factor in
Proposition~\ref{calcs:B2.9} pulls back to
\(\omega_{K/F}(-1)^{v_L}\epsilon_L\): residue norm
pulls the quadratic character back to \(\epsilon_L\),
and the norm of the base uniformizer is its square.
Thus both choices give the labels of
Propositions~\ref{calcs:B2.13} and~\ref{calcs:B2.15},
with the two residue characters cancelling at positive
even inner level. The scalar-orbit convention then transports the identical pairs. This leaves rank-two comparisons for the even outer and ramified inner families outside those earlier results.
\end{proof}

\begin{lemma}[Nonmatching tests with two odd levels]\label{calcs:B2.11}\label{calc:308l}
For a repeated quadratic type with odd outer and inner levels and an unramified inner field, the compact construction and corrected Weil induction have matching scalar factors. They also have matching quadratic factors at larger test depth and at disjoint leading data of depth at most the source depth. Over a ramified quadratic base the comparison is unchanged
by multiplying the inducing label by the quadratic character of
the residue field of \(L\), extended trivially on a uniformizer
of the base.
\end{lemma}
\begin{proof}
Let \(E/F\) be either quadratic base of Proposition~\ref{calc:308k}, \(e=e(E/F)\), and \(L/E\) unramified quadratic. Take odd integers \(0<r<m\), \(j=(r+1)/2,\ b=(m+1)/2,\ D=m/e\). Choose \(\mu\) on \(E^\times\) with coefficient \(a\) on \(U_E^b\), \(v_E(a)=-m\), generating the quadratic top orbit. Choose \(\Xi_r\) on \(L^\times\) with coefficient \(\beta\) on \(U_L^j\), \(v_L(\beta)=-r\), of regular normalized residue over \(k_E\). Put
\begin{equation*}
\fitmath{.987\linewidth}{H=a+\beta,\quad \Xi=\Xi_r(\mu\circ N_{L/E}),\quad
 \eta=\omega_{E/F},\quad V=\Ind_{L/F}(\Xi\nu),
 \quad \nu(x)=(-\eta(-1))^{v_L(x)}.}
\end{equation*}
By induction in stages \(\nu|_{F^\times}=\det\Ind_{L/F}1\) and \(\lambda_{L/F}(\psi)=-\eta(-1)=\nu(H)\). The four wild characters are distinct by the two successive regular frequencies (use an unramified enlargement splitting the conjugates over \(E\)). We prove the scalar and higher quadratic signs, and the disjoint signs below or at \(D\). For ramified \(E/F\), write \(\epsilon_L\) for the quadratic
residue character extended trivially on a uniformizer of \(E\),
and set \(\nu_*=\nu\epsilon_L\). We first work with \(\nu\).

Write \(\frP^l\) for shifts of the \(L\)-ideal chain over \(F\), \(U^l=1+\frP^l\), \(B=\End_E L\). Projection onto \(B\) and the semilinear summand preserves all grades, by conjugation by a trace-zero generator of \(E\) and division by two. Take the rank-two regular compact character \(\Lambda_r\) over \(E\) on \(J_r=L^\times(U^j\cap B)\) with label \(\Xi_r\) and coefficient \(\beta\). On \(J=J_rU^b\) put \(\Lambda(g)=\Lambda_r(g_0)\mu(\det_E g_0)\), where \(g_0\) is the linear part. This is a character: after scaling by \(E^\times\) to chain units the discarded product of semilinear terms has grade \(2b=m+1\), and the projections are \(B\)-bilinear. Its coefficient on \(U^b\) is \(H\).

For self-intertwining conjugate elements of the ordinary coset \(H+\frP^{1-b}\) into \(B\) by \(U^b\), as in Proposition~\ref{calc:308i}: on the semilinear complement \(1-\Ad_a\) multiplies by the unit \(1-a/a^\sigma\). Each corrected element \(Z\) recovers the same generator of \(E\) by a conjugacy-equivariant limit. For \(E/F\) unramified take successive \(q^2\)-power iterates of \(\pi^m Z\). For \(E/F\) ramified and \(c\) lifting \(\overline{\pi^m a^2}\), take \(\pi^{(m+1)/2}Z(\pi^m Z^2/c)^{-1/2}\) with principal square root; this equals the same expression for \(a\) since \(Z/a\) is principal in \(B\). Thus a corrected intertwiner centralizes \(E\). Restrict to \(J_r\), cancel \(\mu\circ\det_E\), and apply rank-two regular intertwining. This proves supercuspidality of \(\Pi=\mathrm{c\!-\!Ind}_J\Lambda\).

The basis \(1,H,P_a(H),HP_a(H)\), \(P_a(T)=N_{E/F}(T-a)\), is adapted with grades \(0,-m,-m-r,-2m-r\) since \(P_a(H)=\beta(a-a^\sigma+\beta)\). On the upper unipotent intersection write \(g=1+Y\). The fixed first vector forces the field multiplier into \(U_L^j\); hence \(Y\) has grade \(j\) or higher with semilinear part of grade at least \(b\). The linear part satisfies \(Y_0(1)\in\pp_L^b\). The last covector is the trace of an \(E\)-linear covector whose first coefficient in the basis \(1,\varpi_E^r\beta\) is deeper than the second by at least \(m-r\). Indeed each \(x+ya\in\pp_E^i\) has \(v_E(y)\ge i+m\) and differs from \(x+yH\) by a term of grade at least \(i+m-r\); apply the last covector on all ideals and use trace duality. Since this covector kills \(Y\), its normalized \(E\)-linear version times \(Y_0\) has both entries in \(\pp_E^b\), by the same duality. Thus both diagonals of \(Y_0\) have grade at least \(b\) since \(j+m-r\ge b\); its determinant does too by the first column. In the determinant linearization the correction vanishes by \(2\det Y_0=(\tr Y_0)^2-\tr(Y_0^2)\): in the phase \(\tr_F(aY_0^2)\) can be replaced by \(\tr_F(HY^2)=0\), since discarded terms have grades at least \(2b-m=1,\ 2j-r=1\) or are semilinear. Thus \(\Lambda(g)=\psi(\tr_F(HY))=\psi_N(g)\), giving the raw Whittaker vector on \(N_4J\).

The scalar proof of Proposition~\ref{calcs:B1.9} now works with low level \(b\) and high levels \(\lfloor eh/2\rfloor+1,\lceil eh/2\rceil\) for scalar height \(h\). A low scalar (including equality when integral) translates \(a\) without changing its top orbit size. On \(J\) its determinant character factors through \(N_{E/F}\det_E g_0\) to the required precision: after splitting the two embeddings the relative determinant uses at least two semilinear entries in every nonconstant term, thus grade \(\ge2b\). This permits scalar transfer from lower tests. The high reference \(V_0=\Ind_{L/F}\nu\) is tame of determinant one.

For quadratic tests the formulas \eqref{eq:calculation-30}, \eqref{eq:calculation-31} hold with field \(L\) and coefficient \(H\), with \(g(H)\) in place of the argument called \(H\) in \eqref{eq:calculation-30}. Disjoint equality here means distinct quadratic residue orbits for \(e=1\), or unequal normalized squares for \(e=2\). To check the compact projections put \(\ell=\max(\lceil D\rceil,\lceil t\rceil)\), \(\alpha=\pi^\ell H,\ d=e\ell-m\). In the integral chart the basis \(1,\alpha,P_{\pi^\ell a}(\alpha),\alpha P_{\pi^\ell a}(\alpha)\) has grades \(0,d,2d+m-r,3d+m-r\). The divided chart subtracts \(e\) from the last two grades. We use the chart of the larger depth. The change to the scaled test polynomial is upper integral unipotent and preserves the auxiliary chain in the divided case since both pairs of polynomial coefficients then lie in \(\pp_F\). Integral lower factors at level \(\lceil\ell/2\rceil\) have physical grade at least \(b\). In the divided chart the differences of the physical grades from \(0,1,0,1\) are nondecreasing since \(m-r\ge2,\ d\ge1\). Thus for \(e=2\) the lower part at chain level \(\ell\) reaches grade \(\ell\ge b\); for \(e=1\) here \(\ell\ge m+1\) and entries already have depth \(\lfloor\ell/2\rfloor\ge b\). This gives the ordinary law required in Proposition~\ref{calc:308g}. The higher middle-digit comparison is unchanged since \(P_{\pi^\ell a}\) and the quartic polynomial reduce to powers of the variable in the higher integral case. At lower or disjoint equal depth the source endpoint is a field unit after the prescribed division and acts by \(\Xi\); the two low charts have no middle digit.

In the divided low chart put \(u=\lfloor\ell/2\rfloor\),
\(v=\lceil\ell/2\rceil\). For test ceiling \(s\) the physical
lower factor has diagonal depths \(v\) and lower depth \(u+\ell-s\),
sufficient for its ordinary group. The endpoint \(f(X)/\pi^2\)
is central times principal at lower depth and the equal ramified
type is one-dimensional. We derive the support without assuming
the field support of an unweighted test. Put
\[
 V'=y^{-1}e_1,\quad \Delta=\det y,\quad S=-f(G)/\pi^2,\qquad
 \mathfrak a_\ell=
 \begin{pmatrix}\pp^v&\pp^{u+1}\\ \pp^u&\pp^v\end{pmatrix}.
\]
Here \(S\) is a unit of the chain order and commutes with \(G\).
By the row and column comparisons of Proposition~\ref{calcs:B1.6},
\(W=\Delta V'\) in the direct cell and \(W=V'\) in the dual cell
are congruent to \(e_1\) and \(Se_1\), respectively, modulo
\(\pp^v\oplus\pp^u\). In particular \(W\) is integral before any
bound on \(\Delta\). Write
\[
 W^\perp=(-W_2,W_1),\qquad
 Q(W)=\det(W,GW)=W_1^2-pW_1W_2+nW_2^2 .
\]
For \(h\in\pp^{u+1}\) take \(z=\Delta h\) in the first case and
\(z=h/\Delta\) in the second. In both cases the conjugate
of \(1+zE_{12}\) is \(1+hWW^\perp\in1+\mathfrak a_\ell\).
Comparing its two characters gives
\(\phi_\ell(h(\Delta-Q(W)))=1\) and
\(\phi_\ell(h(\Delta^{-1}-Q(W)))=1\), respectively.
The annihilator of \(\pp^{u+1}\) is \(\pp^v\).
Since \(p,n\in\pp\) and \(u+1\ge v\), the second coordinate
of \(W\) is needed only modulo \(\pp^u\), even when \(u=0\).
Now \(Q(e_1)=1\) and \(Q(Se_1)=\det S\) by commutation.
Thus \(Y=y\) or \(yS\), respectively, has determinant in \(U_F^v\).
In both cases \(Y^{-1}e_1\equiv e_1\bmod\pp^v\oplus\pp^u\).
The last row of \(Y\) is therefore in
\(\pp^u\times U_F^v\). Clearing the upper-right entry on the
left puts \(Y\) in \(1+\mathfrak a_\ell\), since the remaining
first diagonal entry is the determinant divided by the second.
This gives the two ordinary cells. The column has volume one in the divided coordinates. The column rescaling \(q^{-2}\) cancels the \(q^2\) from \(|\det y|^{1/2}\). Undoing the middle-root scaling contributes \(\omega_\Pi(\pi)^{-1}\omega_\tau(\pi)^{-2}\), removing the endpoint divisions by \(\pi,\pi^2\). The signed phases are therefore those in Proposition~\ref{calcs:B1.9}.

Arithmetically work on \(L\otimes_F E'\) for test field \(E'\), with component ramification index \(c\) over \(F\). For \(t\le D\) compare the inducing test character to the trivial one, retaining \(\Xi\nu\) on both sides, on increments of grade \(\lceil cD/2\rceil\). When \(cD\) is even, the source base is unramified and the test ramified, so \(t<D\) and the lower test is linear on this group; any nonlinear source term is common. Otherwise one has a single ordinary shell. The correction \(\nu\) is unramified and the endpoint ratio a unit. In disjoint ramified equality with distinct rational normalized squares \(u_0,w_0\), \(f(X)/f(0)\) reduces to the square \((1-w_0/u_0)^2\), hence the extra ramified test correction is trivial. At unramified equality the odd-depth test rectifier is trivial on units. For \(t>D\) compare to \(V_0\) using initial and residual levels \(\lfloor ct/2\rfloor+1,\lceil ct/2\rceil\). Since \(2\lceil ct/2\rceil>cD\), norm linearization gives the same cancellation as Proposition~\ref{calcs:B1.9}, including scalar-leading tests. The disjoint or unequal leading strata give the common conductor \(8(1+\max(t,D))\) and both Euler factors are one. 
Suppose now that \(E/F\) is ramified. Since \(k_L/k_E\)
is quadratic, the residue character \(\epsilon_L\) is trivial on
\(k_E^\times\), hence on \(E^\times\) by the choice of extension.
Replacing \(\nu\) by \(\nu_*\) preserves the determinant and every
scalar, lower and disjoint endpoint above, whose leading term
lies in \(E\). At greater depth use the tame reference
\(\Ind_{L/F}\nu_*\), still of determinant one,
and the unchanged values on principal units. Only the matching
signs at depth \(D\) and the inverse remain.
\end{proof}

\begin{proposition}[Matching tests over an unramified quadratic base]\label{calcs:B2.12}
For the two odd-level types of Lemma~\ref{calcs:B2.11} over an unramified quadratic base, every matching quadratic test has the same individual compact and arithmetic factor. The construction is bijective on these field labels modulo conjugacy and extends to their common scalar translates.
\end{proposition}
\begin{proof}
Take \(E/F\) unramified in Lemma~\ref{calc:308l}. Thus \(L/F\) is unramified quartic, \(m=2b-1>r=2j-1>0\), and \(\nu=(-1)^{v_L}\). Every matching test is induced from \(\eta=\mu^{-1}\zeta\) on \(E\), of lower perturbation height \(h=\Sw\zeta<m\), by Proposition~\ref{calc:308k}. The complete signed comparison holds in this family. Here are the projection and sum details, with \(\sigma\) the nonidentity automorphism of \(E/F\). For the additive character \(\phi_m=\psi(\pi^{-m}\cdot)\), choose the ordinary coefficient \(C_\zeta\) for \(\psi_E\), zero at height zero, using the quadratic logarithm at grade \(h/2\) for positive even \(h\). Put
\begin{equation*}
\fitmath{.987\linewidth}{s=\pi^m a,\quad M=\pi^m H,\quad A=s-\pi^m C_\zeta,\quad
 t=\max(r,h),\quad d=m-t,\quad l=t-r,\quad z=\pi^d,\quad
 \Delta=m-r=d+l,\quad n_0=\max(j,b-d).}
\end{equation*}
Write \(g_x(Z)=N_{E/F}(Z-x)\), \(f(Z)=N_{L/F}(Z-M)\), \(Y=g_A(M)/z,\ B=f(A)/z^2\). Both are units: \(M-A\) has valuation \(d\) by inner regularity, and \(M-A^\sigma\) is a unit. Let \(G=M_A\) denote multiplication in \((1,A)\), and write \(M_u^x\) for multiplication by \(u\) in \((1,x)\). The answer is
\begin{equation}\label{eq:calculation-39}
\fitmath{.86\linewidth}{w_m(\Pi\times\tau_\eta)=
             \Xi(zY)^{-1}\eta(z^2B)^{-1}
                  \phi_m(2\Tr_{L/F}M-4\Tr_{E/F}A).}
\end{equation}
\proofstep{1}{Direct and dual integral cells}\hypertarget{proofstep:521806}{}  Work first with middle simple-root weight \(z\). The physical basis is \((1,M,Q,MQ)\), \(Q=g_s(M)/\pi^\Delta\). Indeed,
\(\bar M=\bar s\) generates \(k_E/k\) and
\[
 \bar Q=(\bar s-\bar s^\sigma)\,\overline{\pi^r\beta}
\]
generates \(k_L/k_E\), so the four reductions form a basis. Its Whittaker function has middle weight \(\pi^\Delta\). In the test basis \((1,M,Y,MY)\) the change to physical coordinates is
\[
 P=\begin{pmatrix} I&T\\0&\pi^l V\end{pmatrix},
 \qquad V-I\in\pi^d M_2(\OO_F),
\]
where \(V\) is upper unipotent.
Indeed \(Y=\pi^l Q+t_0+t_1M\) with \(t_i\) integral, and \(M^2\) contributes \(\pi^\Delta Q\). Project the transported function on the ordinary trace character of multiplication by \(M\) on \(K_b^{(4)}\). The operator is integral in this basis: the chart spans \(\OO_E+\pi^l\OO_L\) since \(Q\) generates the inner residue and \(M-s\in\pi^\Delta\OO_L\). More explicitly the four columns in \((1,s,\pi^l Q,\pi^l sQ)\) have invertible reduction (the change from \(M\) to \(s\) costs \(\Delta-l=d>0\)). The multiplier \(Y\) and its inverse preserve this order. They commute with the coefficient, so the field eigenvalue survives projection.

In this basis divide \(f=g_A^2+(a_0+a_1 Z)g_A+b_0'+b_1'Z\). The block identity in the proof of Proposition~\ref{calcs:C2.7} is a polynomial identity here:
\begin{equation*}
\fitmath{.987\linewidth}{P_0(y)M_Y=\diag(I,-y M_B)U,
 \qquad U=\begin{pmatrix}I&J/z\\0&I-a_1 E_{12}\end{pmatrix},
 \qquad J_{21}=-a_1.}
\end{equation*}
Here \(a_i\in\pp^d,\ b_i'\in\pp^{2d}\), by expanding the two pairs of roots congruent to \(A,A^\sigma\) modulo \(\pi^d\); in particular \(J/z\) is integral. The coefficient has upper-left block \(G\), lower-left block \(zE_{12}\), upper-right block \(-z M_B E_{12}\), and after conjugation by \(U\) its lower-right block is \(G\). The first-row lower-block detector in the dual integral therefore gives the column in \((\pp^b)^2\), of volume one, with trivial character. Put \(k=-yM_B\) there. After extracting the upper phase \(\phi_m(-2a_1)\) and field endpoints, the direct and dual quartic arguments are conjugates of \(\diag(k,I)\) and \(\diag(I,k)\) by \(P\) and \(P'=PU^{-1}\), respectively, in physical coordinates. Both changes have the same block form with \(V'-I\) of depth at least \(d\). The test contributes the endpoint \(\eta(-B)^{-1}\), with its minus canceled by JPSS.

To see the exact effect of projection, factor either change as \(\diag(I,\pi^l I)P_0'\) with \(P_0'\) integral upper unipotent. Conjugation by \(P_0'\) preserves \(K_b\). Factor the projection variable into an upper rectangular block and a block lower triangular matrix. The latter after weighting belongs to physical \(K_b\), so its character cancels. The upper block \(X\in\pi^bM_2\) has physical increment \(X/\pi^l\) and its character is \(\phi_m(zX_{21})\). At the identity this cancels exactly, retaining value one. For the first diagonal argument the increment moves to the left as \(kX\); for the second as \(X(V'kV'^{-1})^{-1}\). Thus projection multiplies the raw values by the indicators of
\begin{equation*}
\fitmath{.987\linewidth}{(0,1)(k-I)\in(\pp^{b-d})^2,\qquad
 (k^{-1}-I)e_1\in(\pp^{b-d})^2}
\end{equation*}
respectively. In the dual description conjugate the projector by \(U\) at the same time, which preserves the lower-left coefficient.

The inducing character on the arithmetic side is \(\eta\). Its quadratic compact label differs by the unramified sign, invisible at \(-B\) and \(z^2B\) by their even valuations.

The test is supported on \(N_2 E^\times K_b\) in \((1,A)\). In the first raw diagonal argument the fixed last covector absorbs the field multiplier into \(U_L^j\), by the perfect unramified trace pairing on the physical lattice. In the second the fixed first vector does the same. Thus modulo the left upper group the raw diagonal lies in \(K_j^{(2)}\). This last assertion follows by stripping the upper rectangular block and taking the diagonal blocks of \(N_4K_j^{(4)}\); conjugation by the upper \(V'\) preserves the cut. For a multiplication matrix in the test, its last row or the inverse first column detects the depth of the field increment exactly. Consequently the two quotient cells are represented by
\(k=M_u^A,\qquad u\in U_E^{n_0}/U_E^b,\)
times the same right \(K_b\) volume. Conversely these representatives are in support by the evaluation below. The ordinary trace characters on the right \(K_b\) cancel by the two diagonal coefficient identities.

\proofstep{2}{Evaluation on the cells}\hypertarget{proofstep:526410}{}  The physical basis differs from \((1,s,Q,sQ)\) by \(I+O(\pi^\Delta)\). The raw diagonal argument, after removing the upper rectangular shear, has varying block \(k\) or \(V'kV'^{-1}\). Compare it to the \(E\)-linear diagonal with varying entry \(u\) in \((1,Q)\). Their difference has depth at least \(n_0+d\ge b\) since \(A-s,V'-I\) have depth at least \(d\). For either physical diagonal matrix \(D_*\) so obtained, its value equals
\begin{equation}\label{eq:calculation-40}
\fitmath{.86\linewidth}{\mu(u)\phi_m\big(
       \tr(M_{\rm phys}(D_*-I))-
                       \Tr_{E/F}(s(u-1))\big).}
\end{equation}
Indeed the actual \(E\)-linear diagonal \(D_0\) contributes \(\mu(u)\) times the inner trace of \(\beta(D_0-I)\), and the ordinary error uses \((D_*-D_0)D_0^{-1}\). To omit \(D_0^{-1}\) in that error, terms from the physical basis change or from \(M-s\) have depth at least \(2n_0+\Delta\ge m+1\). In the varying block the remaining change is conjugation of \(M_u^s\) by \(I+O(\pi^d)\). Its first commutator against \(M_s^s M_{u^{-1}-1}^s\) has trace zero by commutativity. All further terms have depth at least \(2n_0+2d\ge m+1\). This proves \eqref{eq:calculation-40}.

For the first argument the upper rectangular shear is linear in \(k-I\), so adding its phase replaces the first trace in \eqref{eq:calculation-40} by \(\tr(G(k-I))\). For the second, writing \(P'\) with upper block \(T'\), the shear is \(T'(I-k^{-1})V'^{-1}/\pi^l\). Its linear part together with the diagonal trace again gives \(\tr(G(k-I))\). The remaining correction is
\begin{equation*}
\fitmath{.987\linewidth}{\tr\big((G-V'^{-1}(M_{\rm phys})_{22}V')
             (I-k^{-1}-(k-I))\big)
 \equiv\Tr_{E/F}((A-s)(1-u^{-1}-(u-1)))\pmod{\pp^{m+1}}.}
\end{equation*}
For this congruence the second factor has depth \(2n_0\); replace the physical block by \(M_s^s\) modulo \(\pi^\Delta\), then use the same first-commutator cancellation and \(2n_0+2d\ge m+1\). Multiplying by the test value \(\eta(u)\), the direct and dual sums have summands respectively
\begin{equation*}
\fitmath{.987\linewidth}{\zeta(u)\psi_E(-C_\zeta(u-1)),\qquad
 \zeta(u)\psi_E(-C_\zeta(1-u^{-1})).}
\end{equation*}
They are nonzero sums with equal value. For \(h\le r\) both summands are identically one. Otherwise \(n_0\le\lceil h/2\rceil\), and averaging over \(U_E^{\lfloor h/2\rfloor+1}\) cuts both sums to \(U_E^{\lceil h/2\rceil}\), by the ordinary character and the first derivatives \(1,u^{-2}\) of the two phases. At odd \(h\) both are now constant; at even \(h\) the remaining two Gaussian coefficients are opposites by the logarithm choice. They give the same nonzero value since \(-1\) is a square in \(k_2\). This proves the integral ratio. Returning to the usual Whittaker character by \(\diag(I,zI)\) supplies \(\omega_\Pi(z)^{-1}\omega_\tau(z)^{-2}\), yielding \eqref{eq:calculation-39}. The determinant and column change contribute \(q^{4d(s_{\rm RS}-1/2)}\), giving conductor \(8+4(m+t)\) after undoing the additive scale.

\proofstep{3}{Tate comparison and recovery of labels}\hypertarget{proofstep:529552}{}  Over \(L\) the two characters of the tensor have heights \(t,m\) and endpoints \(M-A,M-A^\sigma\) for the scaled additive character. Their products and the corresponding norm endpoints are \(zY,z^2B\). Both heights are odd unless \(h>r\) is even. In that case the normalized residual Tate sum on \(k_4\) is \(-1\): its quadratic coefficient is lifted from \(k_2^\times\), since the inner height \(r\) is lower. Diagonalize the trace form in \(1,\sqrt c\) for a nonsquare \(c\in k_2^\times\); the product of the normalized quadratic sums is \(\chi_{k_2}(c)\chi_{k_2}(-1)=-1\). This cancels the unramified factor \((-1)^d\) from \(\nu(zY)\). The quartic induction constant is squared. The additive trace is precisely \eqref{eq:calculation-39}, and the two tensor heights give the same conductor. Euler factors and their duals are trivial.

Within this family the inverse has no further ambiguity. The field character \(\Xi\) determines \(m\), and a second presentation after aligning Frobenius changes \(\mu\) to \(\mu\kappa\) of the same top digit. A regular inner residue requires \(\Sw\kappa\le r\), since a higher scalar leading digit would be rational over \(k_E\); it then preserves \(r\). The inner compact type changes by \(\kappa^{-1}\circ\det_E\), leaving the outer type unchanged. Conversely an intertwiner of two compact labels forces equal \(m\) by the conductor and conjugate quadratic leading digits by Proposition~\ref{calcs:B1.11}. Align the embeddings and digits by Frobenius. The ordinary-coset corrections in the proof of Lemma~\ref{calcs:B2.11} then give an \(E\)-linear intertwiner. Restriction to the two inner groups and cancellation of the first determinant twist implies equivalence of the two inner compact inductions after the relative scalar twist (by compact Frobenius reciprocity). Their minimal scalar conductors give equal \(r\), and their conductors force \(\Sw\kappa\le r\). The regular rank-two inverse gives precisely the asserted field-label equivalence. On the Weil side restriction gives precisely Frobenius conjugacy since the four characters are distinct. This completes the signed result and inverse for these labels and their common scalar translates.
\end{proof}

\begin{proposition}[Matching tests over a ramified quadratic base]\label{calcs:B2.13}
For the two odd-level types of Lemma~\ref{calcs:B2.11} over a ramified quadratic base, multiply the arithmetic inducing label by the quadratic residue character of the unramified inner field, extended trivially on a base uniformizer. With this correction, all individual scalar and quadratic factors agree. The resulting correspondence is bijective modulo field conjugacy and extends to scalar translates.
\end{proposition}
\begin{proof}
Take \(E/F\) ramified and \(L/E\) unramified as in
Lemma~\ref{calc:308l}. By that lemma the correction
\(\nu_*=\nu\epsilon_L\) preserves every nonmatching comparison.
We use \(V=\Ind_{L/F}(\Xi\nu_*)\). The induction
constant is \(-\eta(-1)\), since the unramified quadratic
constant is \(-1\) at conductor one over \(E\) and
\(\lambda_{E/F}^2=\eta(-1)\).

We use the tensor test itself, with compact label \(\theta=\mu^{-1}\zeta\) on \(E\), \(h=\Sw_E\zeta<m\). Every matching test has this form after orientation: the leading normalized square determines the ramified field since \(m\) is odd, and the oriented leading characters cancel. Its arithmetic inducing character is \(\theta\xi\), where the local ramified quadratic comparison gives \(\xi|_{U_E^1}=1,\ \xi|_{F^\times}=\eta\) as in the odd quadratic tests above. Write \(C_\zeta\) as in Proposition~\ref{calcs:B2.12}, using the quadratic logarithm on grade \(h/2\) at positive even height. Set
\begin{equation*}
\fitmath{.987\linewidth}{s=\pi^b a,\quad M=\pi^b H,\quad A=s-\pi^b C_\zeta,\qquad
 t=\max(r,h),\quad d=m-t,\quad l=t-r,\quad \Delta=m-r,
 \quad \varepsilon=d\bmod 2,\quad z=\pi^{1+\lfloor d/2\rfloor}.}
\end{equation*}
Thus \(v_L(M-A)=1+d\) by inner regularity, \(v_L(M-A^\sigma)=1\). In the notation \(g_x,f,Y,B\) of Proposition~\ref{calcs:B2.12} we have \(v_LY=\varepsilon,\ v_EB=2\varepsilon\). For \(\phi_b=\psi(\pi^{-b}\cdot)\) the compact answer is
\begin{equation}\label{eq:calculation-41}
\fitmath{.86\linewidth}{w_b(\Pi\times\tau_\theta)=
  \eta(-1)^\varepsilon\Xi(zY)^{-1}\theta(z^2B)^{-1}
         \phi_b(2\Tr_{L/F}M-4\Tr_{E/F}A).}
\end{equation}
\proofstep{1}{Projections on period-two lattice chains}\hypertarget{proofstep:534658}{}  We give the changes in the proof of Proposition~\ref{calcs:B2.12}, now measuring all shifts on the period-two chain. The physical basis there has \(Q=g_s(M)/\pi^{1+\Delta/2}\), weights \((0,1,0,1)\). For the test basis \((1,M,Y,MY)\) use weights \((0,1,\varepsilon,1+\varepsilon)\), writing \(P_2^n\) for the two-dimensional shift ideals. The change to physical coordinates has lower diagonal block \(\pi^{(l+\varepsilon)/2} V\), with \(V\) upper unipotent and \(V-I\in P_2^d\). Indeed \(Y=\pi^{(l+\varepsilon)/2}Q+t_0+t_1M\) with \(v_E t_0\ge\varepsilon,\ v_E t_1\ge\varepsilon-1\) and \(V=I+zt_1 E_{12}\). Thus after factoring out this diagonal scaling on the left the change preserves the auxiliary chain. Its ideal of index \(n\) in \(L\) is
\(\pp_E^n+\pp_L^{n+l}.\)
Indeed relative to the basis \((1,s,\pi^{(l+\varepsilon)/2}Q,\pi^{(l+\varepsilon)/2}sQ)\) the upper shear preserves the chain and replacing \(s\) by \(M\) costs at least \(\Delta-l=d>0\) after weighting. When \(l>0\), \(Y\) is an \(E\)-element of grade \(\varepsilon\) modulo grade \(l+\varepsilon\); when \(l=0\) it is a unit. Consequently multiplication by \(Y\) translates the chain by \(\varepsilon\), so its eigenvalue survives the ordinary projection at grade \(b\).

The block identity of Proposition~\ref{calcs:B2.12} still holds. In \(f=g_A^2+(a_0+a_1X)g_A+b'_0+b'_1X\) the first affine term has order at least \(2+d\) at \(A\), the second at least \(4+2d\). To see this, factor over the unramified quadratic extension into two quadratics pairing each conjugate of \(M\) over \(E\) with its ramified conjugate. Each differs from \(g_A\) by an affine polynomial with coefficient orders at least \(2+d,1+d\); divide the product of the errors by \(g_A\). Hence the upper block \(J/z\) has shift at least \(\varepsilon\) (use \(J=-M_{a_0+a_1 A}(I-a_1E_{12})-b'_1E_{12}\)), and the lower diagonal differs from one by shift \(\ge d\). The change \(P U^{-1}\) has the same bounds as \(P\). The field endpoint \(M_B\) translates the test chain by \(2\varepsilon\), so quotienting by the test type at this endpoint is valid.

In the dual detector the available first-row lower blocks have shift \(b-\varepsilon\), so the row depths are \(\lceil(b-\varepsilon)/2\rceil,\lfloor(b-\varepsilon)/2\rfloor+1\). The annihilator for \(\phi_b\) gives exactly the column block in \(P_2^{b+\varepsilon}\), with trivial right phase as in \eqref{calc:262a}. For the ordinary projector, the lower triangular factor after scaling is again in the physical grade \(b\). The upper rectangular factor \(X\in P_2^{b+\varepsilon}\) has phase \(\phi_b(zX_{21})\). Pairing its first column against the last row of \(k-I\) gives depths \(\lfloor(b-d)/2\rfloor,\lceil(b-d)/2\rceil\) on that row; pairing its last row against \((k^{-1}-I)e_1\) gives the reversed depths. Thus either cut on a multiplier requires exactly grade \(b-d\). The raw fixed-vector and fixed-covector cuts give grade \(j\) by the ideal argument in \eqref{calc:262a}: multiplication by a field difference translates every ideal by its valuation, so a change invisible against the last covector after precomposition by a grade-\(j\) increment has valuation at least \(j\). A triangular matrix in the physical grade-\(j\) congruence group has both diagonal blocks in \(1+P_2^j\). On the test group the last row and inverse first column detect these shifts by opposite parities in \((1,A)\). The quotient cells are therefore the same \(U_E^{n_0}/U_E^b\), \(n_0=\max(j,b-d)\), with a common right ordinary volume as in Proposition~\ref{calcs:B2.12}.

For the two trace calculations in \eqref{eq:calculation-40} use graded errors in place of integral powers. The physical basis change is of relative grade \(\Delta\), and \(A-s\) of grade \(\ge1+d\) gives basis change of grade \(\ge d\). Thus \(2n_0+\Delta,2n_0+2d\ge m+1\); a trace error with the additional coefficient of grade one is killed by \(\phi_b\) since \(m+2=2b+1\). The first commutator trace again vanishes. The two sums are precisely those in Proposition~\ref{calcs:B2.12} for \(\zeta\); their ratio is one at odd \(t\), and at even \(t=h>r\) is the ratio of opposite nondegenerate quadratic sums over \(k_F\), namely \(\eta(-1)\). The upper phase, JPSS sign and central rescaling are the same polynomial identities as in Proposition~\ref{calcs:B2.12}, giving the stated phase. For the volumes the detector column has depths \(\lfloor(b+\varepsilon)/2\rfloor+1,\lceil(b+\varepsilon)/2\rceil\), so its \(\phi_b\)-self-dual volume is \(q^{-\varepsilon}\). The factor \(|\det y|^{1/2}=q^\varepsilon\) at \(y=-k M_B^{-1}\) cancels this since \(v_F\det M_B=2\varepsilon\); the ordinary quotient volumes agree by right invariance.

\proofstep{2}{Arithmetic signs}\hypertarget{proofstep:539414}{}  Induce the two characters on \(L\) with test factors \(\theta\xi\) and \((\theta\xi)^\sigma\) pulled back by norm. Their heights are \(t,m\); the induction constants multiply to one. The ordinary endpoint products are \(zY,z^2B\), so the extra factors relative to the character values in \eqref{eq:calculation-41} are the inverses of \(\nu_*(zY)\xi(z^2B)\). Choose a trace-zero uniformizer \(\pi_E\). Then \(\xi(\pi_E)^2=\eta(-1)\), and the two arguments have respective orders \(2+d,4+2d\). The unit contributions of \(\epsilon_L\) and \(\xi\) cancel because
\begin{equation*}
\fitmath{.987\linewidth}{f(A)=N_{L/E}(M-A)\,N_{L/E}(M-A^\sigma)^\sigma ,
 \qquad zY=(M-A)(M-A^\sigma).}
\end{equation*}
After removing the indicated uniformizer powers, conjugation on the second norm does not alter its residue since its order is even. The quadratic residue character on \(k_L\) is pulled back from \(k_F\) by the residue norm. The remaining rectifier is therefore \((-\eta(-1))^d\eta(-1)^d=(-1)^d\). At even \(t\) there is also the normalized residual quadratic sum on \(k_L\) with coefficient in \(k_F^\times\). Its value is \(-\eta(-1)\) by diagonalizing the trace form as in Proposition~\ref{calcs:B2.12}. This gives exactly \(\eta(-1)^\varepsilon\). The two linear phases add to the trace in \eqref{eq:calculation-41}. The spectral correction is \(2\varepsilon+4v_F(z)=4+2d\) times \(s_{\rm RS}-1/2\) in the exponent of \(q\). Undoing the additive scaling gives Swan \(8b-4-2d=2(m+t)\), hence the common conductor \(8+2(m+t)\), with both Euler factors one.

The inverse argument of Proposition~\ref{calcs:B2.12} applies: the top normalized square recovers the ramified base and the two orientations are exchanged by its involution. Over the aligned base the same inner twist and intertwining argument gives precisely \(\Xi\) modulo the two conjugations. On the arithmetic side \(L/F\) is biquadratic, \(\nu_*\) is invariant and the four characters are distinct. The two-sided correspondence therefore includes all common scalar translates of this family.
\end{proof}

\begin{proposition}[Even inner level over an unramified base]\label{calcs:B2.14}\label{calc:308o}
For an unramified quadratic base and unramified inner field, an odd outer level admits every smaller even inner level, including level zero. The compact construction corresponds bijectively to the corrected Weil induction, with all individual scalar and quadratic factors. At positive even inner level the correction includes the quadratic residue character; at level zero it is the unramified induction sign.
\end{proposition}
\begin{proof}
Assume \(E/F,L/E\) both unramified quadratic, \(m=2b-1\), and keep the degree-two outer character \(\mu\), coefficient \(a\), and notation of Lemma~\ref{calc:308l}, Proposition~\ref{calcs:B2.12}. Let \(r=2j<m\), with \(U_E^0=\OO_E^\times\). For \(r>0\) use the rank-two inner compact type Proposition~\ref{calc:308h} over \(E\), with scalar label \(\Xi_r\) and quadratic-logarithm coefficient \(\beta\) on \(U_L^j\). For \(r=0\) take the regular Green representation \(\rho_\theta\) of \(\GL_2(k_E)\), with \(\theta\) a regular tame character of \(L^\times\), and the depth-zero type on \(E^\times\GL_2(\OO_E)\) with uniformizer value \(-\theta(\pi)\). Put \(\Xi_0=(-1)^{v_L}\theta\) and take any \(\beta\in\OO_L^\times\) of degree two over \(k_E\) on reduction. Write \(H=a+\beta,\ \Xi=\Xi_r(\mu\circ N_{L/E})\), and set
\begin{equation*}
\fitmath{.987\linewidth}{\xi(x)=(-1)^{v_L(x)}\Xi(x)
   \begin{cases}
    \chi_{k_L}(\overline{x\pi^{-v_L(x)}}),&r>0,\\
    1,&r=0 .
   \end{cases}}
\end{equation*}
Here \(\chi_{k_L}\) is the residue quadratic character, trivial on \(k_E^\times\). We prove all signs and the inverse for the same compact construction as Lemma~\ref{calcs:B2.11}, now using these inner representations, with Weil induction of \(\xi\).

\proofstep{1}{Type and nonmatching tests}\hypertarget{proofstep:543349}{}  The linear-part projection in Lemma~\ref{calcs:B2.11} works unchanged because the discarded grade \(2b=m+1\) is deeper than the inner kernel level; it restricts to the actual irreducible inner type times \(\mu\circ\det_E\). The ordinary law on \(U^b\) has coefficient \(H\) since \(b\ge j+1\). The correction of intertwiners into the \(E\)-linear group only uses \(m\) and the top digit. Inside that group use regular rank-two intertwining, or cuspidality of the finite representation at \(r=0\): a noncentral Cartan diagonal would force invariance under a nontrivial full residue root group.

For the Whittaker line use the physical basis \(1,M,Q,MQ\) of Proposition~\ref{calcs:B2.12}, with \(\Delta=m-r,\ Q=g_s(M)/\pi^\Delta\). Write \(\kappa=\bar s-\bar s^\sigma\), so \(\bar Q=\kappa\,\overline{\pi^r\beta}\). The ordinary upper law in Lemma~\ref{calcs:B2.11} needs a check because now \(2j=r\). For \(1+Z\) in the upper intersection the semilinear part has depth at least \(b\), and \(Z_0\) has depth at least \(j\). At \(j=0\) the field scalar is a unit by determinant valuation. In the inner basis \(1,Q\) the first column of \(Z_0\) has depth \(b\) by the fixed first vector; both diagonal entries do also by the last covector as in Lemma~\ref{calcs:B2.11}, since \(j+\Delta\ge b\). Thus the leading digit of \(Z_0\) is strictly upper and \(Z_0^2\) has depth at least \(2j+1\). The same determinant correction proof as in Lemma~\ref{calcs:B2.11} now works: the missing unit of precision for \(\tr_F(\beta Z^2)\) follows from this square bound. We use the inner upper fixed line for the Weyl operators if \(j>0\); the quadratic log term is invisible. At \(j=0\) use the finite upper Whittaker line of character \(x\mapsto\Psi_E(x/\kappa)\), with \(\Psi_E\) the residue trace character. It supplies precisely the \(\beta\)-trace on this digit. This gives the normalized compact Whittaker coefficient on the same support bound as before. The same argument applies in \(1,M,Y,MY\) when \(h\le r\) in Proposition~\ref{calcs:B2.12}, since \(Y\) has residue equal to \(\bar Q\) plus a ground \(k_E\)-scalar.

All scalar tests and all nonmatching quadratic tests of Lemma~\ref{calcs:B2.11} use only the ordinary character and endpoints with normalized residue in \(k_E^\times\): at low scales they are polynomials in the quadratic leading element, with nonzero residue by disjointness, and at higher scales they are central times principal. Thus their actions are scalar also in these inner types, and the extra character of \(\xi\) is trivial on them. The projection bounds, spherical comparison and Tate-shell calculations in Lemma~\ref{calcs:B2.11} require no change. The same holds for scalar translations of the outer coefficient and for the central character.

\proofstep{2}{Matching tests with \(h>r\)}\hypertarget{proofstep:546200}{} Assume that the quadratic test is matching and that \(h>r\).  Keep all notation and the projected cells of Proposition~\ref{calcs:B2.12}. The residue of \(Y\) is in \(k_E^\times\), so it still acts scalarly. Before the inner coefficient is evaluated the support bound is the same with cutoff \(j\), meaning the full unit group for \(j=0\). In that case the physical compact group is integral up to scalar and the fixed last row or first vector forces scalar valuation zero; the test support then gives the unit bound. A nonzero grade-\(j\) diagonal digit on either cell has zero Whittaker coefficient. For positive \(j\) its Weyl operator is a nonzero diagonal digit paired nontrivially with the upper line, and at \(j=0\) a diagonal entry of residue different from 1 changes the finite upper character. Indeed the basis changes at this digit are trivial modulo \(\pi\), and the projector has already imposed \(n_0\ge b-d\), so the semilinear errors lie in the ordinary subgroup. Consequently replace \(n_0\) by \(\max(j+1,b-d)\). This is at most \(\lceil h/2\rceil\); the estimates for \eqref{eq:calculation-40}, the two toral sums and the arithmetic signs all apply, since \(2(j+1)+\Delta>m\). On the Weil side the extra residue character at the combined endpoint \(zY\) is again trivial.

\proofstep{3}{Matching tests with \(h\le r,\ j>0\)}\hypertarget{proofstep:547470}{} Assume that the quadratic test is matching, with \(h\le r\) and \(j>0\).  Here \(l=0,\ d=\Delta\), and \(Y\) has regular residue over \(k_E\). In the basis \(1,M,Y,MY\) the ordinary projector is already the identity on the type. The same two support bounds in Proposition~\ref{calcs:B2.12} give \(u\in U_E^j/U_E^b\). We use \(k=M_u^A\) and \(D_*=\diag(k,I)\). In the dual expression the signed companion identity gives exactly
\(P_0(-k M_B^{-1})=U M_Y^{-1}D_* .\)
Thus the inner field operator acts on the left of the very same diagonal coefficient. No scalar action of this regular endpoint is being assumed.

To check the diagonal phases compare \(D_*\) with the true \(E\)-linear diagonal \(D_0=\diag_E(u,1)\) in \(1,Y\). The changes from \(1,A,Y,AY\) to the chart are identity modulo \(\pi^\Delta\). The error \(D_*-D_0\) has depth \(j+\Delta\ge b\). In its ordinary trace one can drop the multiplier \(D_0^{-1}\) in \((D_*-D_0)D_0^{-1}\), even though \(2j+\Delta=m\). Indeed this error is a conjugacy difference, so its first commutator pairs to zero against \(s(D_0^{-1}-I)\); the other errors have depth at least \(2j+2\Delta>m\). The full linear trace therefore cancels the test trace by the upper-left block \(G\). Put \(C'=(M-A)/z\), \(c=\bar C'\), \(y=\bar Y=\kappa c\). In the inner basis \(1,y\) multiplication by \(c\) has matrix
\begin{equation*}
\fitmath{.987\linewidth}{C=\begin{pmatrix}0&-\kappa N c\\
                       1/\kappa&\Tr c\end{pmatrix}}
\end{equation*}
over \(k_E\). The remaining quadratic-logarithm phase of the diagonal and \(\zeta(u)\) is zero because \(C_{11}=0\). This uses only the residue for the quadratic term; the preceding linear cancellation took place before reduction.

The residual quotient after the factors in \eqref{eq:calculation-39} is now
\begin{equation*}
\fitmath{.987\linewidth}{\sum_{x\in k_E}
          (v,W(\Ad_y)^{-1}T(x E_{11})v).}
\end{equation*}
Indeed the direct sum has only the digit zero, with value one. The symplectic form is that of Proposition~\ref{calcs:B1.7} for \(C\) since subtracting a scalar does not change it. With \(e_0=E_{12}\), \(f_0=-\kappa E_{11}\), one has \(\langle e_0,f_0\rangle=1\). Modulo the field radical \(\Ad_y e_0=-e_0+\Tr(c) f_0/(\kappa^2 N c)\), by multiplication of the displayed matrices. For the quarter turn \(w\), the translation sum on \(v\) is \(|k_E|^{1/2}\gamma_E W(w)v\) under the conventions of Proposition~\ref{calcs:B1.7}. Formula \eqref{eq:calculation-23} in one plane therefore gives the quotient \(\chi_{k_E}(\langle\Ad_y e_0,f_0\rangle)=\chi_{k_E}(-1)=1\). Arithmetically the remaining Tate middle sum is \(-\chi_{k_L}(c)\), by the quadratic trace-form calculation of Proposition~\ref{calcs:B2.12}. The correction at \(zY\) is \((-1)^{m-r}\chi_{k_L}(\kappa c)=-\chi_{k_L}(c)\). They cancel, proving \eqref{eq:calculation-39}.

\proofstep{4}{The tame inner test \(r=h=0\)}\hypertarget{proofstep:550383}{} It remains to treat \(r=h=0\).  Take \(C_\zeta=0,\ A=s,\ Y=Q,\ z=\pi^m\). Let \(y=\bar Y=\kappa\bar\beta,\ n=N_{k_L/k_E}y,\ t_0=\Tr_{k_L/k_E}y,\ q_0=|k_E|\). We use the same diagonal argument. Here the ordinary trace error in replacing \(D_*\) by \(D_0\) is zero modulo the additive conductor: the basis change has depth \(m\), its first commutator has trace zero against \(sD_0^{-1}\), and \(2m>m\). After taking out
\(\Xi(z)^{-1}\mu(N_{L/E}Y)^{-1}\eta(z^2B)^{-1}\phi_m(-2a_1)\)
the direct residue sum equals one by finite upper equivariance, and the dual quotient is
\begin{equation*}
\fitmath{.987\linewidth}{Z=\sum_{u\in k_E^\times}\zeta(u)
       (v,\rho_\theta(y)^{-1}\rho_\theta(\diag(u,1))v).}
\end{equation*}
Here \(v\) is the unit Whittaker vector specified above. Evaluate the coefficient by taking the trace against the upper projector \(q_0^{-1}\sum_x\Psi_E(-x/\kappa)\rho_\theta(1+xE_{12})\). In the basis \(1,y\) the matrix \(y^{-1}\diag(u,1)(1+xE_{12})\) has determinant \(u/n\), trace \(u(t_0-x)/n\), and nonzero lower-left entry. The finite cuspidal character is zero for distinct split roots, minus the sum of the two parameter values for conjugate nonsplit roots, and minus the single parameter value at a noncentral Jordan element. Thus the sum is indexed once by each \(\lambda\in k_L^\times\), with \(u=nN\lambda,\ x=t_0-\Tr(\lambda^{-1})\). Put \(\vartheta=\theta(\zeta\circ N_{L/E})\) on units. Substitution of \(\lambda^{-1}/\kappa\) gives
\begin{equation*}
\fitmath{.987\linewidth}{Z=-\zeta(N\bar\beta)\theta(\kappa)^{-1}\Psi_L(-\bar\beta)
                q_0^{-1}\sum_{v'\in k_L^\times}\vartheta(v')^{-1}\Psi_L(v').}
\end{equation*}
The same quotient follows from the two Tate factors. The tame factor gives the displayed normalized sum times \(\vartheta(\pi^m)^{-1}\) using the full characters. The high endpoint is \(C_2=M-s^\sigma\) with residue \(\kappa\), and \(Y=\beta C_2,\ B=N_{L/E}\beta\,(N_{L/E}C_2)^\sigma\). Removing the displayed common factors produces \(\zeta(N\bar\beta)\theta(\kappa)^{-1}\Psi_L(-\bar\beta)\) and the minus from \(\Xi_0(\pi)=-\theta(\pi)\) since \(m\) is odd. The inner tame character is regular after the scalar twist, so has no invariants.

The determinant weights and additive scaling are those of Proposition~\ref{calcs:B2.12}, including \(t=0\). The inverse argument there applies with the inner rank-two inverse of Proposition~\ref{calcs:B1.7} or the finite Green inverse. The inner scalar minimum distinguishes \(r\), and at zero the remaining scalar changes only the tame norm label. At positive even \(r\) the extra character in \(\xi\) is fixed and Frobenius-invariant. Consequently these proofs cover all odd outer levels with an unramified inner quadratic field and regular or tame inner label.
\end{proof}

\begin{proposition}[Even inner level over a ramified base]\label{calcs:B2.15}\label{calc:308p}
For a ramified quadratic base, unramified inner field, and odd outer level, the compact construction at every smaller even inner level, including zero, has a two-sided Weil correspondence with all individual scalar and quadratic factors. The tame correction is the one specified below; its positive-level and depth-zero prescriptions differ by the quadratic residue character.
\end{proposition}
\begin{proof}
We use the ramified base \(E/F\) of Proposition~\ref{calcs:B2.13}, with \(L/E\) unramified quadratic, \(m=2b-1\), now \(r=2j<m\). We use the inner labels and compact representation of Proposition~\ref{calc:308o} over \(E\), including \(\Xi_0=(-1)^{v_L}\theta\) in the tame case. Take a trace-zero uniformizer \(\rho\) of \(E\), let \(\epsilon_L\) be the residue quadratic character extended trivially on \(\rho\), and put \(\delta=\omega_{E/F}\). Set
\begin{equation*}
\fitmath{.987\linewidth}{\nu_*=(-\delta(-1))^{v_L}\epsilon_L,\qquad
 \xi_{\rm out}=\Xi
   \begin{cases}\nu_*\epsilon_L,&r>0,\\ \nu_*,& r=0.\end{cases}}
\end{equation*}
Then \(\Pi\) corresponds to \(\Ind_{L/F}\xi_{\rm out}\), with the full signed comparison and inverse on these labels. To see why the two prescriptions differ, write the matching test representation's compact label as \(\lambda=\mu^{-1}\zeta\), and its Weil inducing character as \(\lambda\xi_T\). The ramified quadratic rectifier \(\xi_T\) is trivial on principal units, restricts to \(\delta\) on \(F^\times\), and \(\xi_T(\rho)^2=\delta(-1)\). Hence
\begin{equation*}
\fitmath{.987\linewidth}{\nu_*\,(\xi_T\circ N_{L/E})=\nu_*\,(\xi_T^\sigma\circ N_{L/E})=(-1)^{v_L}.}
\end{equation*}
Indeed the two unit quadratic characters cancel and \(N_{L/E}\rho=\rho^2\in F\). Thus the two arithmetic characters on \(L\) are the inner Weil label multiplied respectively by the lifts of \(\zeta\) and \(\mu\lambda^\sigma\). The inner label is \((-1)^{v_L}\Xi_r\epsilon_L\) for \(r>0\) by Proposition~\ref{calc:308h}, and \(\theta\) for \(r=0\). Both quartic induction constants together give one.

The character changes on the source are invisible on \(E^\times U_L^1\). All scalar and nonmatching endpoints after normalization are in this group by Lemma~\ref{calc:308l}: at disjoint ramified equality \(H^2\) and \(X^2\) have distinct ground normalized residues, so the leading quotient \(1-X^2/H^2\) is a nonzero ground residue. The ordinary character already acts scalarly on the source at grade \(b\ge j+1\). Thus the proofs in Proposition~\ref{calcs:B2.13}, Proposition~\ref{calcs:B2.14} for these tests use only scalar operators here too. The compact projection, intertwining and upper line calculations in Proposition~\ref{calcs:B2.14} apply in chain grades. In particular the linear part of an upper increment has strictly upper digit in the \(E\)-basis \(1,Q/\rho\) below: the first column lies in \(\pp_E^b\), and the normalized last covector's first coefficient has depth \(m-r\) or more by the approximation of \(x+ya\) by \(x+yH\) on every ideal. Therefore the second diagonal change has depth at least \(\min(b,j+m-r)=b\). This gives the extra grade for the square of the linear increment when \(2j=r\).

\proofstep{1}{Weighted projections}\hypertarget{proofstep:556485}{}  Keep \(s,M,A,t,d,l,\Delta,\varepsilon,z,Y,B\) from Proposition~\ref{calcs:B2.13}. Now \(\Delta\) is odd. Put
\begin{equation*}
\fitmath{.987\linewidth}{z_0=\pi^{1+\lfloor\Delta/2\rfloor},\qquad
 Q=g_s(M)/z_0,\qquad
 \kappa=\overline{\pi^b(s-s^\sigma)/(z_0\rho^{r+1})}\in k_F^\times .}
\end{equation*}
The physical basis \(1,M,Q,MQ\) has weights \(0,1,1,2\), since \(v_LQ=1\) and \(\overline{Q/\rho}=\kappa\,\overline{\rho^r\beta}\) is regular over \(k_E=k_F\). The test weights are \(0,1,\varepsilon,1+\varepsilon\). In the change \(P\) of Proposition~\ref{calcs:B2.13} the lower diagonal block is now \(\pi^{(l+\varepsilon-1)/2}V\), with \(V-I\) of shift at least \(d\), by \(Y=\pi^{(l+\varepsilon-1)/2}Q+t_0+t_1 M\), \(V=I+z t_1E_{12}\). This exponent is a nonnegative integer. The upper triangular change after removing the scaling preserves the test chain since \(v_E t_0\ge\varepsilon,\ v_E t_1\ge\varepsilon-1\). The change to a split basis using \(s\) in place of \(M\) costs at least \(\Delta-l=d\). The resulting ideals are again \(\pp_E^i+\pp_L^{i+l}\). For \(l=0\), \(Y\) has grade one and translates the full ideal chain; for \(l>0\) the translation by \(\varepsilon\) follows as in Proposition~\ref{calcs:B2.13}. The polynomial divisibilities and bounds for the upper companion change \(U\) there use only the closeness to \(A,A^\sigma\), so \(PU^{-1}\) has the same bounds.

The lower factor of the projector has shift at least \(b\) in the physical chain since the relative lower weight gain is \(l\ge0\). In the upper phase \(z_0/\pi^{(l+\varepsilon-1)/2}=z\), so the two detector cuts and column volume of Proposition~\ref{calcs:B2.13} are unchanged. The raw row and column conditions give \(U_E^j\), interpreted as the entire unit group when \(j=0\); in that case the fixed row or column forces the central \(E\)-scalar to have valuation zero because the remaining compact part preserves the chain. The toral cells have initial cutoff \(\max(j,b-d)\) and right level \(b\). The column volume \(q^{-\varepsilon}\) cancels the centred determinant weight \(q^\varepsilon\) also for a non-scalar endpoint.

If \(h>r\), \(Y/\rho^\varepsilon\) has ground residue, and the inner operator is scalar. The nonidentity grade-\(j\) diagonal digit gives zero by the upper-line argument of Proposition~\ref{calcs:B2.14}, including the nonidentity residue unit at \(j=0\). Indeed \(V,V'\) act trivially on that digit and \(n_0+d\ge b\) puts all off-linear errors in the ordinary group. The effective cutoff is \(n_0=\max(j+1,b-d)\), which satisfies
\begin{equation*}
\fitmath{.987\linewidth}{n_0\le\lceil h/2\rceil,\qquad 2n_0+\Delta\ge m+1,\qquad
 2n_0+2d\ge m+1.}
\end{equation*}
Hence the two trace comparisons and toral sums of Proposition~\ref{calcs:B2.13} apply. Their quotient is \(1\) at odd \(h\) and \(\delta(-1)\) at even \(h\). The two arithmetic characters above give the same answer: the inner correction on the combined endpoint \(zY\) is \((-1)^d\), since its normalized residue is ground, and for even \(h\) the low Tate sum is \(-\delta(-1)\).

\proofstep{2}{Residual quotient at \(h\le r\)}\hypertarget{proofstep:559599}{} Suppose that \(h\le r\).  Here \(l=0,\ d=\Delta,\ \varepsilon=1\). The two bases are adapted to the same full chain and no extra projection changes a type vector. Write \(C'=\rho^r(\beta+C_\zeta)\), \(C_2=M-A^\sigma\); then \(Y/\rho\) reduces to \(y=\kappa c,\ c=\bar C'\). Take the true inner basis \(1,Y/\rho\). The variable diagonal is compared with \(\diag_E(u,1)\) in this basis; dividing the second vector by \(\rho\) does not change that diagonal. The two basis changes of grade \(\Delta\) give the first-commutator cancellation of Proposition~\ref{calcs:B2.14} with precision \(2j+2\Delta\ge m+1\), also at \(j=0\). At positive \(j\) the full linear phase cancels before reduction. The inner residual coefficient \(c\) has upper-left entry zero in \(1,y\). The remaining operator on the dual side is the same \(W(\Ad_y)^{-1}\) as in Proposition~\ref{calcs:B2.14}, since the factor \(\rho\) acts centrally. The one-plane quotient there is now \(\chi_{k_F}(-1)=\delta(-1)\), not necessarily one. Arithmetically the low Tate sum is \(-\delta(-1)\chi_{k_L}(c)\) and the inner correction at \(zY\) is \(-\chi_{k_L}(c)\), since \(2+d\) is odd and \(\kappa\) is ground. This gives the same signed answer as \eqref{eq:calculation-41}, with \(\lambda\) the compact test label.

Finally let \(r=h=0\). Then \(A=s,\ z=\pi^b,\ Y=Q,\ C_2/\rho\) reduces to \(\kappa\), and \(y=\kappa\bar\beta\). Extract
\begin{equation*}
\fitmath{.987\linewidth}{\Xi(z\rho)^{-1}\mu(N_{L/E}(Y/\rho))^{-1}
           \lambda(z^2B)^{-1}\phi_b(-2a_1)}
\end{equation*}
from the centred compact factor. The finite upper character in \(1,Y/\rho\) is \(x\mapsto\Psi_E(x/\kappa)\). Thus the full remaining quotient is the finite character calculation at the end of Proposition~\ref{calcs:B2.14}, now with \(q_0=q\):
\begin{equation*}
\fitmath{.987\linewidth}{-\zeta(N\bar\beta)\theta(\kappa)^{-1}\Psi_L(-\bar\beta)
       q^{-1}\sum_{v\in k_L^\times}
          \big(\theta(\zeta\circ N_{L/E})\big)(v)^{-1}\Psi_L(v).}
\end{equation*}
In particular there is no implicit quadratic character of \(v\) here; it was canceled by the two residue rectifiers at the start. The two arithmetic characters have respective tame and high factors at scale \(\pi^b\) and endpoint \(C_2\). Relative to the extracted terms the uniformizer sign is minus since \(v_L(z\rho)\) is odd and \(\Xi_0=(-1)^{v_L}\theta\). The other factors follow from \(Y=\beta C_2,\ B=N\beta\,(NC_2)^\sigma\) and \(C_2/\rho\equiv\kappa\), where the norms are to \(E\). This proves the displayed finite quotient arithmetically. The spectral and additive changes in Proposition~\ref{calcs:B2.13} still give conductor \(8+2(m+t)\), including \(t=0\).

The inverse in Proposition~\ref{calcs:B2.13} uses the inner compact inverse from Proposition~\ref{calcs:B2.14} for the two present levels. The correction depends on whether \(r\) is positive even or zero. This distinction is intrinsic after the common top field is recovered: the minimum of the inner scalar height is \(r\), read from the inner character modulo norm twists (the residue quadratic correction does not change any positive height). Choose \(\mu\) realizing this minimum before recovering the remaining label. At height zero divide the recovered outer character by \(\nu_*(\mu\circ N_{L/E})\) to obtain \(\Xi_0\), then multiply by \((-1)^{v_L}\) to recover the regular tame parameter. Here \(\nu_*(\mu\circ N_{L/E})\) denotes the product of characters. All corrections are invariant under field conjugation. This proves the signed result for these labels and common scalar translates.
\end{proof}

\paragraph{Transport of matrix coefficients and Whittaker functionals.}
We spell out the normalization used in the remaining charts.
Fix an index of Propositions~\ref{calcs:B2.7}--\ref{calcs:B2.8}.
Write \(V\) for its outer compact model on \(N\), of dimension
\(D=1\) or \(q^4\), and \(T\) for the inducing space on \(J_r\)
of the inner representation, including the determinant twist.
We use this construction when \(H_2\subset J_r\) acts on \(T\)
by the selected character. In compact induction let \(i_2\)
denote inclusion of the vectors supported on \(J_r\) and
\(p_2\) evaluation at one, so \(p_2i_2=1\).
The inner character space corresponds to
\(\operatorname{Hom}_N(V,\Pi)\). Tensor this correspondence
with \(V\) and use evaluation onto the \(N\)-isotypic space.
It transports \(i_2,p_2\) to maps
\[
 i:T\otimes V\longrightarrow\Pi,\qquad
 P:\Pi\longrightarrow T\otimes V,\qquad Pi=1 ,
\]
where \(P\) vanishes on the other \(N\)-types. Thus the rows
of \(P\) are smooth dual vectors. For \(J_r^0\) the unit part
of \(J_r\), both maps intertwine \(H=J_r^0 N\) with its model
\(\rho\). Indeed \(J_r^0\) normalizes \(H_2\) and preserves
the index by its scalar restriction there. The normalizer
arrows give its inner action tensored with \(W\) at even outer
level, with trivial extra factor at odd level.

For an admissible linear representative \(g\), normalize the
inner Hecke function to one at \(g\), and write \(K(g)\)
for the corresponding outer value. Then
\hypertarget{matrix-transport-polarized}{}\[
 P\Pi(g)i=(p_2\pi_2(g)i_2)\otimes K(g).
\]
Indeed each \(T\)-matrix entry on the left is a multiple of
\(K(g)\) by the one-dimensional intertwining assertion.
Pair with the adjoint kernel on the inverse coset, giving
both compact groups volume one in their respective algebras.
The outer multiplier of this multiple is
\(\operatorname{vol}(NgN)\tr(K(g)K(g)^*)/D\).
It equals \(\operatorname{vol}(H_2gH_2)\): at positive
Cartan distance \(a\) with unramified base this is
\(q^{4a}q^{-2a}=q^{2a}\), using at even level the rank
\(q^2\) and scale \(q^{1-a}\) of the partial isometry.
With ramified base it is \(q^{2a}q^{-a}=q^a\).
At distance zero both multipliers are one. Equality of the module pairings proves the identity.
In particular the matrix coefficient is supported in
\(NJ_rN\), whose determinant-valuation-zero part is \(H\).

Let \(U\) be the upper unipotent group in the physical flag
and \(\psi_U\) the indicated Whittaker character. For a row
\(\ell\) satisfying \(\ell\rho(u)=\psi_U(u)\ell\) on
\(U\cap H\), take the functional
\[
 \mathcal L(w)=\frac{1}{\operatorname{vol}(U\cap H)}
   \int_U \psi_U(u)^{-1}\ell P\Pi(u)w\,du .
\]
The integral has compact support by supercuspidality and
the fixed determinant on \(U\). It gives
\(\mathcal L(i v)=\ell(v)\).
More generally \(\mathcal L(\Pi(g)i v)=\ell P\Pi(g)i v\)
whenever \(g\in J_r\) and
\(U\cap (NJ_rN g^{-1})=U\cap H\), by the same left
equivariance. Thus at a nonunit field endpoint it remains
to verify precisely this intersection. A right factor in
\(H\) acts on \(v\) by the full model \(\rho\).

\begin{lemma}[Even outer level and lower matching perturbations]\label{calcs:B2.16}\label{calc:255fj}
Let the outer base and inner field both be unramified quadratic, in odd residue characteristic. At positive even outer level, the corrected construction has matching individual quadratic factors for every matching perturbation of height at most the inner level, including inner level zero.
\end{lemma}
\begin{proof}
Write \(k=k_F,\ q=|k|\), with residue additive character \(\Psi\) as in Proposition~\ref{calc:308h}, and take \(E/F,L/E\) unramified quadratic with odd residue characteristic. We retain the notation of Lemma~\ref{calc:308l}, Proposition~\ref{calcs:B2.12}, Proposition~\ref{calc:308o}, with even outer level \(m=2b\), inner level \(0\le r<m\) and \(j=\lceil r/2\rceil\). We use the quadratic logarithm for the outer label \(\mu\) on \(U_E^b\) and the same choices of inner label and coefficient as in those sections. The arithmetic quartic label is exactly Proposition~\ref{calc:255ew}, so over \(L\) it is \(\Xi=\Xi_r(\mu\circ N_{L/E})\) times \((-1)^{v_L}\), and at positive even \(r\) also times the residue quadratic character. At zero \(\Xi_0=(-1)^{v_L}\theta\). For a matching test let \(\eta=\mu^{-1}\zeta\) be its Weil character, \(h=\Sw\zeta<m\), using 0 for tame or unramified. Thus at field units its compact label is \(\eta\chi_E\), where \(\chi_E\) denotes the quadratic character of \(k_E^\times\) inflated to units, by Proposition~\ref{calcs:B1.7}. We prove the individual rank-two sign for \(h\le r\).

\proofstep{1}{Compact coefficient from the inner model}\hypertarget{proofstep:564792}{}  Put \(M=\pi^m(a+\beta),\ s=\pi^m a,\ \kappa=\bar s-\bar s^\sigma\). With \(J_r\) the inner inducing group and \(N\) the group of Proposition~\ref{calc:255eu} at \(M\), use \(J=J_rN\). Its action on the model is the actual inner compact action times \(\mu\circ\det_E\) and the normalized outer \(W\) on \(J_r\), and the Heisenberg action on \(N\). Indeed \(J_r\) stabilizes the ordinary character at grade \(b+1\) by its scalar restriction there, and these are the normalizer arrows of Proposition~\ref{calcs:B2.7}. The \hyperlink{matrix-transport-polarized}{transport identity} gives every matrix entry of this model with support in \(J\), since \(J_r\) normalizes \(N\). This argument also works for any physical basis below by simultaneous transport. The parity normalization in Proposition~\ref{calcs:B1.7} and that in Proposition~\ref{calcs:B2.7} give the same \(W\) on \(\GL_2(k_E)\): in the parity model the determinant is 1 on diagonal matrices, since each diagonal anti plane is rotated by a norm-one element of order prime to the residue characteristic, and the upper/lower split pair has determinant 1 by the permutation formula of Proposition~\ref{calcs:B1.7}. On a plane the determinant of the Weil action is a character of \(\SL_2(k)\), generated by unipotents of order the residue characteristic. Every character of \(\GL_2(k_E)\) factors through determinant by elementary matrices, so this suffices. Uniqueness also follows because the dimension \(q^4\) is prime to \(|k_E^\times|\).

We use \(A=s-\pi^m C_\zeta,\ d=\Delta=m-r,\ z=\pi^d,\ Y=g_A(M)/z,\ B=f(A)/z^2\) as in Proposition~\ref{calcs:B2.12}, with \(C_\zeta=0\) at zero height. The test chart \((1,M,Y,MY)\) is physical, differing by \(I+O(\pi^d)\) from \((1,s,Y,sY)\). Write \(c=\overline{(M-A)/z}\), \(y=\bar Y=\kappa c\), \(n=N_{k_L/k_E}y=\bar B\). Here \(c\) is regular over \(k_E\). On the two diagonal antilinear planes of \(M_2(k_E)\sigma\) take the same line \(D\subset k_E\), the image of the strictly upper matrices in the basis \((1,\bar s)\) by projection to the antilinear part. Take the full strictly upper off-diagonal \(k_E\). This gives a Lagrangian for the form
\(\Tr_{k_E/k}\tr(\kappa X Y^\sigma).\)
We use the fixed unit vector for this Lagrangian and the inner upper line of Lemma~\ref{calcs:B2.11}, Proposition~\ref{calcs:B2.14}. For the test the symplectic plane has the opposite form and line \(D\), so use the complex conjugate model.

Here is a check of the upper law on \(J\) with middle weight \(z\). For an upper unipotent \(1+Z\) write \(Z=Z_0+Z_1\) in linear and antilinear parts. As in Lemma~\ref{calcs:B2.11}, Proposition~\ref{calcs:B2.14}, the fixed first vector forces the inner field unit into \(U_L^j\) at positive \(j\), so \(Z_0\) has depth at least \(j\) and \(Z_1\) at least \(b\). At zero, determinant valuation first forces an integral unit. The first column and last row of \(Z_0\) over \(E\) have depth \(b\) or higher by the first vector and last covector, using \(j+d\ge b+1\) to neglect the change of basis. In particular the grade-\(j\) digit at even inner level is strictly upper. The grade-\(b\) digit of \(Z_1\) is upper triangular with diagonal entries in \(D\), by the same change of basis. Factoring out \(1+Z_0\) on the left does not change these two diagonal digits, even at zero inner level. The outer action of its reduction, upper unipotent, fixes the Lagrangian vector by Proposition~\ref{calcs:B1.7}. Thus the outer raw antilinear phase is the one for \(-Z_1^2/2\) against \(s\). The determinant of \(1+Z_0\) is 1 modulo \(\pi^b\), and its quadratic logarithm equals \(\tr_E(Z_0-Z_0^2/2)\) modulo \(\pi^{m+1}\) for \(j>0\), since \(\det Z_0\) has depth at least \(j+b\). At \(j=0\) the same holds: the lower-left entry of \(Z_0\) then has depth \(m\), as the physical change has depth \(m\) and the lower-left block of \(Z\) is zero. The inner line supplies the linear \(\beta\)-trace, including the finite upper character at zero. The quadratic corrections cancel since \(\tr_F(M Z^2)=0\), the mixed terms are antilinear and \(Z_0^2\) has depth at least \(r+1\) (at even \(r\) use the strictly upper digit). This proves the upper law. Averaging the supported matrix coefficient on the left upper group gives the Whittaker function of value 1 at identity after normalization, with its stated matrix values on \(J\) and support in the upper group times \(J\).

\proofstep{2}{Support of the two integral cells}\hypertarget{proofstep:569659}{}  The ordinary subgroup in Proposition~\ref{calcs:B2.12} is now \(K_{b+1}\). The first-row lower-block detector in the dual integral puts the column in \((\pp^b)^2\), of volume \(q\). For the detector write \(R=c_{\rm col}e_2^t,\ T=e_1 t\), with \(t\) a row of grade at least \(b+1\). With \(n_+,n_-\) the upper and lower block unipotents, direct multiplication gives
\begin{equation*}
\fitmath{.987\linewidth}{P_0(g)n_+(R)n_-(T)
 =\begin{pmatrix} I-TR&Tg^{-1}\\0&I\end{pmatrix}P_0(g)n_+(R).}
\end{equation*}
The right character is trivial by \(E_{12}T=0\). The left character is \(\phi_m(-t c_{\rm col})\). Thus \(c_{\rm col}\) lies in the claimed lattice, whose volume for \(\phi_m\) is \(q\). The right upper rectangle has first column zero, hence acts trivially on the Whittaker vector by the upper law. For every test matrix \(k'\) the polynomial identity is
\(P_0(-M_B^{-1}k')=U M_Y^{-1}\diag(k',I),\)
by multiplying the identity at \(k'=1\) on the right. In particular both test and source field operators occur on the left of the varying digits. For the support bound one can instead write \(P_0(g')M_Y=\diag(I,-g'M_B)U\) as in Proposition~\ref{calcs:B2.12}. Right translation by field operators preserves the compact support bound. The fixed last covector in the direct case and fixed first vector in the dual case give \(K_j\) modulo the upper group, with integrality up to an upper factor at zero. With test support this gives \(k'=M_u^A K_b\), \(u\in U_E^j\), using the convention \(U_E^0=\OO_E^\times\). In the dual cut initially the variable is \(-g'M_B\); to pass to \(k'=-M_B g'\) choose the left upper quotient representative of \(g'\) in the test torus times \(K_b\). The torus commutes with \(M_B\) and this group normalizes \(K_b\). Thus the same representatives suffice. In either case the ordinary phases on the right \(K_{b+1}\) cancel since the source upper-left block is \(G=M_A\).

One may sum over the full compact set \(M_u^A K_b\) with its common upper-intersection volume divided out. Indeed the representatives before multiplication by the fixed dual torus element run over the same subgroup for both integrals, stable under that element, and determinant absolute values are 1. Decompose its Haar measure using
\begin{equation*}
\fitmath{.987\linewidth}{k'=M_u^A(1+\pi^b X\sigma),\qquad
     u\in U_E^j/U_E^{b+1},\quad X\in k_E}
\end{equation*}
modulo \(K_{b+1}\), taking any integral lifts. The linear and quadratic trace phases of the last digit cancel exactly by the same upper-left identity, as in \eqref{eq:calculation-28}. Its diagonal source action modulo the ordinary subgroup is the Weyl operator for \(X\) on the first antilinear plane, since the linear part vanishes on reduction, and the inner group at this grade acts by its ordinary character. The toral diagonal preceding this digit differs from the true \(E\)-linear diagonal by depth \(j+d\ge b+1\). Thus its ordinary correction and inner phases are exactly the ones in \eqref{eq:calculation-40}, Proposition~\ref{calcs:B2.14}: the first commutator against \(s(D_0^{-1}-I)\) vanishes by cyclicity, and \(2j+2d>m\). At odd \(r\) the remaining summands are 1. At positive even \(r\) use the residual inner Weyl sum in Proposition~\ref{calcs:B2.14} since the same matrix \(C\) has \(C_{11}=0\). At zero the toral source also has the outer operator of \(\diag(\bar u,1)\). We evaluate these outer contributions next.

\proofstep{3}{Middle digit and torus action}\hypertarget{proofstep:573162}{}  Write \(v\) for the unit vector of line \(D\), \(T\) for the plane Weyl operators, \(W_1(u)\) for the plane rotation \(u/u^\sigma\), and \(v_+\) for the off-diagonal vector fixed by upper translations. With \(U=\bar u\), the outer action of \(\diag(U,1)\) on the first plane and the upper fixed line is \(W_1(U)\) times \(\chi_E(U)\), by the determinant on the upper \(k_E\). In the basis \((1,y)\) one has
\begin{equation*}
\fitmath{.987\linewidth}{y=\begin{pmatrix}0&-n\\1&\Tr_{k_L/k_E}y\end{pmatrix}
       =w\diag(1,n)
                \begin{pmatrix}1&\Tr_{k_L/k_E}y\\0&1\end{pmatrix},
         \qquad w=\begin{pmatrix}0&-1\\1&0\end{pmatrix}.}
\end{equation*}
The upper unipotent fixes the vector. The diagonal gives \(\chi_E(n)\) and rotates the second plane by \(W_1(n)\). The turn \(w\) exchanges the diagonal planes with multiplier \(\chi_k(-1)\) by the Levi formula of Proposition~\ref{calcs:B1.7}. On the off-diagonal space it sends the upper entry to the negative lower entry, with fixed-line coefficient \(q^{-1}\chi_k(-1)\) by \eqref{eq:calculation-23}: the pairing matrix of the two copies of \(k_E\) is nonsingular alternating and so has square determinant, and \(\gamma^{-2}=\chi_k(-1)\). The two signs cancel.

Consequently the direct and dual outer summands, including the test Weyl coefficient but before the test field-label corrections, are respectively
\begin{equation*}
\fitmath{.987\linewidth}{\chi_E(U)\left|(v,W_1(U)T(X)v)\right|^2,\qquad
  q^{-1}\chi_E(nU)\left|(W_1(n)v,W_1(U)T(X)v)\right|^2 .}
\end{equation*}
The sums of either squared modulus over \(X\) equal \(q\), since the vectors \(T(X)v\) give an orthonormal basis up to phases and \(q\)-fold repetition, by the perfect alternating pairing. The dual column volume cancels the remaining \(q^{-1}\). The compact test label differs from \(\eta\) by precisely \(\chi_E(U)\) in the direct and \(\chi_E(nU)\) in the dual integral. Thus both outer sums cancel these label corrections, also on every residue unit when \(r=0\).

At positive \(r\) the remaining answer is \eqref{eq:calculation-39}, with \(\eta\) the Weil character. For odd \(r\) there are equal counts of the inner toral summands. For even \(r>0\) the direct inner sum has only the zero digit and the dual quotient is 1 by Proposition~\ref{calcs:B2.14}, the sign \(\chi_{k_E}(-1)=1\). At zero the remaining quotient after the common factors of Proposition~\ref{calcs:B2.14} is precisely its finite sum \(Z\), with the same \(\zeta\).

\proofstep{4}{Cancellation of the middle Tate signs}\hypertarget{proofstep:575748}{}  The two heights over \(L\) are \(r,m\), with high unit endpoint \(M-A^\sigma\) reducing to \(\kappa\). Its normalized middle Tate sum is \(-1\) by the trace-form calculation in Proposition~\ref{calcs:B2.12}, since \(\kappa\in k_E^\times\). This uses the quadratic logarithm on \(U_L^b\), preserved by the unramified norm, with the lower inner coefficient giving its ordinary trace there. At odd \(r\) this minus cancels \((-1)^d\) from the quartic label. At even positive \(r\) the lower middle sum is \(-\chi_{k_L}(c)\), and the extra residue factor of the label is \(\chi_{k_L}(y)=\chi_{k_L}(c)\). Their product with the higher minus is 1. At zero the high minus is exactly the one required for \(Z\) in Proposition~\ref{calcs:B2.14}, since \((-1)^m=1\) here. All unit and norm endpoints are those of Proposition~\ref{calcs:B2.12}, Proposition~\ref{calcs:B2.14}, and the induction constant is squared. The determinant variation and middle-root rescaling are unchanged from Proposition~\ref{calcs:B2.12}, giving conductor \(8+4(m+r)\), with trivial Euler factors including the regular tame inner character at zero. This proves the signed comparison.
\end{proof}

\begin{lemma}[Even outer level and higher matching perturbations]\label{calcs:B2.17}\label{calc:255fk}
Under the hypotheses of Lemma~\ref{calcs:B2.16}, the individual quadratic factors also agree for matching perturbations strictly above the inner level and strictly below the outer level.
\end{lemma}
\begin{proof}
Keep Lemma~\ref{calc:255fj} but take \(r<h<m=2b\). We prove the same signed comparison. We use the two bases of Proposition~\ref{calcs:B2.12}, physical \((1,M,Q,MQ)\) and test \((1,M,Y,MY)\), with
\begin{equation*}
\fitmath{.987\linewidth}{d=m-h,\quad l=h-r>0,\quad \Delta=d+l,\quad z=\pi^d,\quad
 y=\bar Y\in k_E^\times,\qquad \bar B=y^2 .}
\end{equation*}
The upper-law calculation above applies to the physical basis with \(Q\) and middle weight \(\pi^\Delta\). We use the changes \(P,P'=PU^{-1}\) of Proposition~\ref{calcs:B2.12}, with upper blocks \(T,T'\) and lower-right blocks \(\pi^l V,\pi^l V'\) respectively. On reduction \(\bar T=M_y,\ \bar T'=-M_y\), in the common residue basis \((1,\bar s)\). Indeed the test matrix of \(Y\) reduces to
\(\left(\begin{smallmatrix}0&-M_{y^2}\\ I&2M_y\end{smallmatrix}\right)\):
its first block-column is exact, and the upper-right block and lower-right blocks follow from the polynomial identity for \(P_0(-M_B^{-1})M_Y=U\) and \(P M_Y= M_{Y,\mathrm{phys}}P\) (the latter gives the last block after using the first). Both \(V,V'\) are upper unipotent, identity modulo \(\pi^d\).

\proofstep{1}{Ordinary projection and the column cut}\hypertarget{proofstep:578370}{}  In the test basis first project the physical Whittaker function to the ordinary character of \(M\) on \(K_{b+1}\), then on the right to the upper rectangle \(n_+(Z)\), \(Z\in\pi^b M_2(\OO_F)\), with its Whittaker character \(\phi_m(z\tr(H Z))\), \(H=E_{12}\). These projections commute since \(2b+1>m\). As in Proposition~\ref{calcs:B2.12} the ordinary projection retains the value 1, by upper and lower factorization after the integral upper change. The additional rectangle projection also retains 1, because physical upper rectangles contribute their full character. In the dual integral write the test variable as \(-k'M_B^{-1}\). The column is in \((\pp^b)^2\) by the detector above, so the additional projection now makes its action trivial, giving volume \(q\).

In the direct integral the rectangle projection adds the cut \((0,1)(k'-I)\in(\pp^{b+1-d})^2\), by moving the rectangle left. In the dual, for a fixed rectangle variable \(Z\), the exact polynomial calculation is
\begin{equation*}
\fitmath{.987\linewidth}{P_0(-k'M_B^{-1})n_+(Z)
   =\diag(I,k')n_-(C)U M_Y^{-1},\qquad
               C=-M_B^{-1} Z.}
\end{equation*}
Here \(n_-\) denotes the lower rectangle. Move \(U\) to the left as in Proposition~\ref{calcs:B2.12}, changing physical coordinates to \(P'\), and retain the full right action of \(Y^{-1}\) on the compact vector. Only the ordinary projector is transported through this endpoint, which commutes with its coefficient. In the dual chart the coefficient is \(U M U^{-1}\) (here \(M\) denotes its test matrix), with lower-right block \(G\), lower-left block \(zH\) and upper-right block \(-z H M_B\), by conjugating with \(P_0(-M_B^{-1})\).

The ordinary projection gives the two cuts of Proposition~\ref{calcs:B2.12} with exponent \(b-d\). For the dual this follows also with \(C\) present, since it commutes with the grade-\(b+1\) projector up to grade \(m+1\), which has trivial character, and a right lower rectangle at grade \(b+1\) is ordinary after physical weighting. More explicitly, in the upper/lower factorization after the integral upper change, the perturbation contributed by \(C\) has weighted lower-left depth \(b+l\), diagonal depths \(b\), and upper-right depth \(b-l\); its products with the weighted projector have diagonal depth at least \(2b+1\), and any upper-right error of depth \(2b+1-l\) has trivial physical upper character. For the support bound the lower and diagonal parts of this perturbation belong to the compact group, while its upper part moves left. This last elimination works before any bound on \(k'\): factor
\begin{equation*}
\fitmath{.987\linewidth}{P'\diag(I,k')n_-(C)P'^{-1}
   =n_+(T' V'^{-1}/\pi^l)\diag(I,V'k'V'^{-1})
       \begin{pmatrix}I&-T' V'^{-1}/\pi^l\\
       \pi^l V'C&I-V'C T' V'^{-1}\end{pmatrix}.}
\end{equation*}
For the last matrix put \(R=\pi^{-l}T'V'^{-1}\),
\(L_0=\pi^l V'C\), and \(D_0=I-L_0R\). Its factorization is
\[
 n_+(-R D_0^{-1})
 \begin{pmatrix} I+R D_0^{-1}L_0&0\\ L_0&D_0\end{pmatrix}.
\]
It is the change of the upper rectangle from its value at
\(C=0\) that has depth at least \(b-l\). The lower factor
has diagonal changes of depth \(b\) or more and lower depth
at least \(b+l\). Thus it lies in the compact group \(J\):
its linear part belongs to the inner group since \(j\le b\),
and the antilinear part has grade at least \(b\).
This suffices for the support bound even when the lower
factor acts nontrivially on the middle space. Conjugation by
the block diagonal takes the upper rectangle to another upper
rectangle for every invertible \(k'\). Consequently the fixed-vector
and test support arguments of the preceding part give the same
compact quotient representatives
\begin{equation*}
\fitmath{.987\linewidth}{k'=M_u^A(1+\pi^b X\sigma)\bmod K_{b+1},\quad
        u\in U_E^{\max(j,b-d)}/U_E^{b+1},\quad X\in k_E ,}
\end{equation*}
with all negative exponents in a unit cut interpreted as 0. Haar factors are common to the two cells, using the upper quotient as above. In particular the estimates for the ordinary projector may be made with \(k'\) integral invertible: one first uses this support bound without the upper projector indicator, using compact support on the right and moving the weighted upper factor to the left.

Here is an extra cancellation at the boundary, needed in the dual. Replace \(k'\) on the left by \((I+\delta)k'\), \(\delta=\pi^b M_w^A\), \(w\in\OO_E\), in this compact integration. At each fixed \(C\) the ratio of the two combined Whittaker integrands under this operation is
\begin{equation}\label{eq:calculation-42}
\fitmath{.86\linewidth}{\phi_m\big(z\tr(H T'(k'^{-1}-I)\delta)\big).}
\end{equation}
For verification write the physical argument after the changes as an upper rectangle of entry \(R\) times a compact matrix. Its diagonal blocks after stripping the rectangle differ by depth at least \(b\) from the true linear diagonal in \((1,Q)\), by \(v_E(u-1)+d\ge b\); the lower block has depth at least \(b+l\). Hence this factor is compact and
\begin{equation*}
\fitmath{.987\linewidth}{R=\pi^{-l}T'[I-(I-CT')^{-1}k'^{-1}]V'^{-1}=\pi^{-l} T'(I-k'^{-1}) V'^{-1}
                                          + O(\pi^{b-l}).}
\end{equation*}
The left varying diagonal acts by its scalar quadratic logarithm, since \(V'\delta V'^{-1}\) is linear on the middle digit. Its diagonal trace together with the opposite test trace gives
\(-z\tr(H T'\delta)\) modulo \(\pp^{m+1}\) by the exact lower-right coefficient identity \(G=V'^{-1}M_{\rm phys,22}V'+z H T'\). The new upper rectangle minus the old one is
\((\pi^{-l}T'-R V')(I-(I+\delta)^{-1})V'^{-1}.\)
Pairing with \(\pi^\Delta H\) gives the other term of \eqref{eq:calculation-42}, since \(d+2b>m\). The identity applies also to a zero integrand as a transformation law. Averaging \eqref{eq:calculation-42} over \(w\) kills \(v_E(u-1)=b-d\): multiplication by \(\bar T'=-M_y\) is invertible and \(a\mapsto\tr(H M_a)\) is a nonzero residue functional. Thus the dual also has the direct cut \(v_E(u-1)\ge b+1-d\). At even inner level the grade-\(j\) digit is eliminated exactly as in Proposition~\ref{calc:308o}, by the inner upper fixed line at positive \(j\), or the finite upper Whittaker line at zero. Indeed the changes of a toral diagonal to its true linear matrix are now ordinary, the grade-\(b\) perturbation has scalar inner action, and the endpoint \(Y\) has scalar inner action because its residue is in \(k_E^\times\). The remaining summation thus has \(u\equiv1\bmod\pi\) and starts at
\begin{equation*}
\fitmath{.987\linewidth}{n_0=\max(\lfloor r/2\rfloor+1,b+1-d)
                         \le\lceil h/2\rceil .}
\end{equation*}
\proofstep{2}{Finite average of the middle digits}\hypertarget{proofstep:584593}{}  The toral phases when \(X=C=0\) are those of \eqref{eq:calculation-40} and its following dual-shear calculation: the required inequalities are \(n_0+d\ge b+1,\ 2n_0+\Delta\ge m+1\). The outer factor at the right endpoint must still be retained. To compute the change at the remaining digits, use the unweighted integral upper change
\(P'_0=\left(\begin{smallmatrix}I&T'\\0&V'\end{smallmatrix}\right)\), before applying the weight \(\diag(I,\pi^l I)\). In these coordinates put
\begin{equation*}
\fitmath{.987\linewidth}{g=P'_0\diag(I,1+\pi^b X\sigma)n_-(C)P_0'^{-1}
             = n_+(D_1)(1+D_2),}
\end{equation*}
where \(D_2\) is block lower triangular. All increments have depth at least \(b\). Moving the upper rectangle past the preceding toral diagonal costs no phase: the error paired with the lower-left coefficient has depth at least \(d+b+n_0>m\). The lower factor after weighting acts by its quadratic logarithm and the two diagonal plane operators. Indeed its lower-left entry has physical depth \(b+l\ge b+1\) and the raw middle law is the quadratic logarithm times the Weyl operator on the antilinear part. This follows by splitting into linear and antilinear parts as in the upper law, with the linear action given by the actual inner determinant twist and ordinary inner trace. The diagonal action at this step uses the true linear splitting on reduction, since the physical change has depth \(\Delta>0\).

The sum of the upper linear and lower logarithmic traces differs from the full quadratic logarithmic trace of \(g\) by the commutator correction
\begin{equation*}
\fitmath{.987\linewidth}{-\tfrac12\tr\big(\bar M_{0}
         [\overline{\pi^{-b}(n_+(D_1)-I)},\overline{\pi^{-b}D_2}]\big)}
\end{equation*}
in the residue character, where \(\bar M_0=\diag(M_{\bar s},M_{\bar s})\). This follows by multiplying the two factors and subtracting half the square; weighting is simultaneous conjugation of coefficient and argument. The full logarithmic trace cancels the test digit and projector character: in the original dual chart the diagonal increment pairs with \(G\), the lower increment with \(-zHM_B\) giving exactly \(z\tr(H Z)\), and its cross term has depth at least \(2b+d\). The same verification in the direct chart uses the upper-left block \(G\); its digit has only an upper rectangle and a first diagonal block, hence zero commutator correction.

Write \(x=X\), and let \(c\in k_E\) be the antilinear coefficient of \(\overline{\pi^{-b}C}\). On a single plane write
\begin{equation*}
\fitmath{.987\linewidth}{\omega(a,v)=\Tr_{k_E/k}(\kappa a v^\sigma),\qquad
   \rho=y/y^\sigma,\qquad a=-y c .}
\end{equation*}
On reduction the two diagonal antilinear entries of \(\pi^{-b}(g-I)\) are \(a,\ x-\rho^{-1}a\), its upper-right and lower-left entries in the same summand are \(-y(x-\rho^{-1}a),\ c\). This follows by conjugating the original lower triangular digit by the upper matrix with entry \(-M_y\). Linear parts pair trivially in the commutator, so the residue correction above is exactly \(-\omega(\rho x,a)/2\). As the projected rectangle varies, \(a\) is uniform on \(k_E\).

Let \(W=W_1(y)\), and use the plane notation of the preceding calculation. The right field endpoint acts on the two diagonal planes by \(W^{-1}\) on each and fixes the off-diagonal vector (the upper determinant of multiplication by \(\rho\) is 1). On the opposite test plane the right endpoint uses \(W^{-2}\) in the conjugate model since \(\bar B=y^2\), with trivial quadratic residue character. After removing the toral terms, the direct digit sum is \(\sum_x |(v,T(x)v)|^2=q\). Divide by this and include the dual column volume \(q\). The residual dual quotient is
\begin{equation*}
\fitmath{.987\linewidth}{q^{-2}\sum_{a,x\in k_E}\Psi(-\omega(\rho x,a)/2)
       (v,T(a)W^{-1}v)
       (v,T(x-\rho^{-1}a)W^{-1}v)
       \overline{(v,T(x)W^{-2}v)} .}
\end{equation*}
By the Weyl law the phase times the second translated operator is \(T(x)W^{-1}T(-a)\). Summing over \(x\) in the last two coefficients thus gives \(q(W^{-2}v,W^{-1}T(-a)v)=q\overline{(v,T(a)W^{-1}v)}\), by averaging the rank-one projector on \(v\) over Weyl translations. A second use of the same identity gives quotient 1. No condition on the order of \(\rho\) has been used.

Since \(r<h\le 2b-1\), we have \(n_0\le\lceil h/2\rceil\). The two remaining toral sums of Proposition~\ref{calcs:B2.12} over \(U_E^{n_0}/U_E^{b+1}\) agree and are nonzero by its derivative cut and quadratic sums: at even \(h\) the two coefficients are opposites and \(-1\) is a square in \(k_E\). The endpoint and scale corrections therefore give \eqref{eq:calculation-39}. On the arithmetic side the higher middle sum is \(-1\) as before, and the lower one is \(-1\) for even \(h\) and 1 for odd \(h\), since the leading lower coefficient is now in \(k_E^\times\). Their product cancels \((-1)^d\), and every extra inner residue character is trivial at \(y\). The two heights give conductor \(8+4(m+h)\), with trivial Euler factors. This proves the signed comparison for all higher matching perturbations.
\end{proof}

\begin{proposition}[Nonmatching tests over an unramified base]\label{calcs:B2.18}\label{calc:255fo}
For the repeated quadratic construction over an unramified base in odd residue characteristic, every nonmatching quadratic factor agrees with its arithmetic counterpart at unequal depths and at disjoint equal-depth leading data. This holds for both outer parities and for either ramification type of the inner field. For an unramified inner field, the matching comparisons above therefore complete the correspondence.
\end{proposition}
\begin{proof}
For the unramified base \(E/F\) of Proposition~\ref{calc:255ew} we prove all rank-two signs away from matching depth, including disjoint equal depth, with either ramification type of the inner quadratic field \(L/E\). Take an inner scalar-minimal label of level \(r\), with the unramified inner choices of Lemma~\ref{calc:308l}, Proposition~\ref{calc:308o} or the tame ramified quadratic construction over \(E\). In the ramified case \(r\) is odd, measured over \(L\), and the inner depth is \(r/2<m\). Write \(\Xi_r\) for the compact field label, \(\beta\) for its coefficient, and \(\Xi=\Xi_r(\mu\circ N_{L/E})\), \(M=\pi^m(a+\beta),\ s=\pi^m a\) as before. The quartic Weil character over \(L\) is \(\Xi\nu\) for the inner rank-two rectifier, with the convention of Proposition~\ref{calcs:B2.14} at zero. At ramified inner level \(\nu\) is tame and restricts to the quadratic character on residue units: the labels agree on principal units and the restriction to \(E^\times\) differs by \(\omega_{L/E}\), by the rank-two construction. Put
\begin{equation*}
\fitmath{.987\linewidth}{m=2b\text{ or }2b-1,\quad p=m+1-b,\quad
 \Delta=\begin{cases}m-r& L/E\text{ unramified},\\
                  m-(r+1)/2& L/E\text{ ramified},\end{cases}
 \qquad Q=g_s(M)/\pi^\Delta .}
\end{equation*}
Here \(g_s(Z)=N_{E/F}(Z-s)\). In either case \(1,Q\) is an integral \(E\)-basis of \(\OO_L\): in the ramified case \(Q\) is a uniformizer, since \(v_L(M-s)=2\Delta+1\). We use the physical basis \((1,M,Q,MQ)\), with middle weight \(\pi^\Delta\). The antilinear decomposition and reductions for Proposition~\ref{calc:255eu} use \((1,s,Q,sQ)\). The change between these bases is principal except possibly when \(L/E\) is ramified and \(\Delta=0\), when its reduction is block lower unipotent.

\proofstep{1}{The compact coefficient with ramified inner field}\hypertarget{proofstep:592138}{}  We give the additional details required for the physical Whittaker vector. We take the inner compact type on \(J_r=L^\times U_{B}^{j}\), \(j=(r+1)/2\), with \(U_B\) for the two-period chain over \(E\). Its restriction twisted by \(\mu\circ\det_E\) on \(U_E^p(2)\) is the character at \(M\), since this group lies in chain grade \(2p-1\ge j\), and \(2p>m\). Put \(J_r^0=\OO_L^\times U_B^j\). This subgroup is integral and preserves the character. We apply Proposition~\ref{calc:255es}, Proposition~\ref{calcs:B2.7} on the inner vectors and dual functionals supported on \(J_r\). The resulting outer matrix entries on elements of determinant valuation zero are supported on \(J_r^0N\), and on that group give exactly the actual inner action times the determinant twist and the stated Heisenberg and normalizer action (trivial extra normalizer action at odd outer level). Indeed coefficient detection on the fixed index gives support in \(N J_r N\), and the determinant valuation of a linear element is zero precisely at the unit part of \(J_r\). This is all that upper averaging requires.

In the upper intersection write \(1+Z\) in linear and antilinear parts \(1+Z_0+Z_1\). The antilinear part has depth at least \(b\) over \(E\). Fixing the first vector implies \(Z_0\in\frP_B^j\), since the field displacement has order at least \(\min(j,2b)=j\). The change from the linear-adapted to the physical basis differs from identity by chain shift at least \(2\Delta+1\) on the underlying \(F\)-lattice chain: the two changed columns are multiples of \(M-s\) by \(1,Q\), respectively. Thus the error of conjugating \(Z_0\) has grade at least \(j+2\Delta+1=2m-j+1\). It lies in ordinary matrix depth at least \(b\), and at even \(m\) and \(\Delta>0\) at least \(b+1\). The diagonal entries and lower-left entry of \(Z_0\) have depth at least \(b\): the two diagonal blocks of an upper increment are strictly upper, and an \(E\)-multiplier which is strictly upper modulo \(\pi^b\) vanishes there by its first column. The upper-right entry of \(Z_0\) has positive depth by the chain.

For \(\Delta>0\), or odd outer level, the same upper-law verification as in Lemma~\ref{calcs:B2.11} and Lemma~\ref{calc:255fj} applies. In detail, the determinant logarithm on \(1+Z_0\) is its trace minus half the trace of its square at the required precision since \(\det Z_0\) has depth at least \(b+1\). At odd outer level the quadratic logarithm term of the determinant itself is invisible. At even level the middle antilinear digit is upper triangular with both diagonals in the common line \(D\) from \((1,\bar s)\), and the raw antilinear quadratic phase supplies the trace against \(-Z_1^2/2\). The mixed trace vanishes, \(\tr_F(MZ^2)=0\), and the \(\beta\)-trace of \(Z_0^2\) vanishes since \(2j=r+1\). This gives the upper character on the specified line. At odd level and \(\Delta=0\) one can also use directly \(\frP_B^{2b-1}\subset\pi^{b-1} M_2(\OO_E)\) with upper-right and diagonal entries of depth at least \(b\); the lower-left entry is already of depth \(b\) by the upper intersection, so the ordinary law suffices.

There is one boundary at \(m=2b,\Delta=0\). Then \(j=2b\), the entire upper intersection lies in \(K_b\), and, in the linear-adapted basis, the compact restriction on \(K_b\) allows arbitrary grade-\(b\) antilinear part and a lower triangular linear part. Its law is the quadratic logarithmic trace at \(M\) times the Weyl operator of Lemma~\ref{calc:255et} on the antilinear part. This follows by multiplication of the linear and antilinear elements, with zero mixed trace and \(2j=r+1\) for the inner square. The allowed strictly upper physical digits form a four-dimensional space: of the six upper entries the only restriction is the vanishing of the linear component of the upper-right block, two independent conditions since the basis change is block lower unipotent on reduction. Projection to the antilinear part is injective there. Indeed if it vanishes, the whole upper-right block is zero, both diagonal blocks are linear and strictly upper, hence zero, and the original digit vanishes. The image is isotropic for Lemma~\ref{calcs:B2.6}, since the full commutator trace on upper digits vanishes by the Hessenberg form and the commutator of two linear lower triangular digits has zero trace against the lower triangular leading coefficient. Hence it is Lagrangian. We use its fixed line for the left Whittaker functional, with zero upper quadratic trace. Its intersection with the strictly lower antilinear plane is zero by the same block argument. Therefore this functional is nonzero on the invariants of that plane: averaging its unit vector over the plane has positive squared norm by Weyl orthogonality.

Averaging the supported coefficient on the left upper group now gives the desired Whittaker functional. In the boundary just considered choose a right vector invariant under the lower antilinear plane with nonzero value, as just proved. Otherwise use the upper line on both sides as in Lemma~\ref{calcs:B2.16}. Normalize the value to 1.

\proofstep{2}{Disjoint chart at or below the outer level}\hypertarget{proofstep:597310}{}  Move scalar-leading lower twists to the source by Proposition~\ref{calcs:B2.9}. We retain the notation of Proposition~\ref{calc:308g} with \(\alpha=M\) and test field \(E'\), negative scaled coefficient \(X\), polynomial \(g\) and \(f=N_{L/F}(Z-M)\). At disjoint equality or lower depth the field endpoint \(g(M)\) is a unit. The test chart \((1,M,g(M),Mg(M))\) has integral cyclic coefficient \(A\), upper Hessenberg with all three subdiagonal entries 1. From physical coordinates it has the weight \(\diag(I,\pi^\Delta I)\) times an integral upper unipotent change: \(g(M)-g_s(M)\) is affine with integral coefficients, and \(M^2=g_s(M)+\Tr_{E/F}(s)M-N_{E/F}(s)\). Project onto the ordinary character at grade \(p\), and also the upper digit at grade \(b\) in even level, as in Proposition~\ref{calcs:B1.6}. The ordinary projection retains the value 1: after the integral upper change, factor its variable into upper rectangle and block lower factor. The latter is ordinary after weighting, the former gives its full Whittaker phase. The additional upper projection retains 1 by upper equivariance. At odd level the field endpoint acts by \(\Xi(g(M))\), since it belongs to the unit part of the compact group and reduces in the unramified inner case to a scalar over \(k_E\). The ordinary projection commutes with it. Hence \eqref{eq:calculation-22}, first line, applies at odd level.

\proofstep{3}{The even middle action}\hypertarget{proofstep:598775}{} Suppose that the outer level \(m\) is even.  We verify that the same projected model and endpoint law used in Proposition~\ref{calc:308h} apply. Here \(A\) on reduction is cyclic with polynomial \(g_{\bar s}^2\). It need not be semisimple. In the integral basis \((1,s,\pi^\Delta Q,\pi^\Delta sQ)\) of the chart lattice it has reduction
\begin{equation*}
\fitmath{.987\linewidth}{A_0=\begin{pmatrix}\bar s&0\\ c&\bar s\end{pmatrix},
                    \qquad c=(\bar s-\bar s^\sigma)^{-1}\in k_E^\times}
\end{equation*}
in linear blocks, by \(M-s=\pi^\Delta Q/(M-s^\sigma)\). In fact that lattice equals \(\OO_E+\pi^\Delta\OO_L\), by the above bases and this identity. On the ordinary isotypic space, correcting the grade-\(b\) action by the inverse quadratic logarithmic trace gives Weyl translations for the form \(\tr(A_0[X,Y])\), with radical the centralizer \(k[A_0]\) of dimension four by cyclicity. In the raw grade-\(b\) digit space take the subgroup \(P\) of block lower triangular digits with linear diagonal entries and arbitrary lower-left block. It has dimension eight over \(k\) and contains the radical. The latter consists of the lower triangular linear matrices with equal diagonals. The image of \(P\) in the symplectic quotient is isotropic of dimension four. Its orthogonal quotient \(P^\perp/P\) consists of the two diagonal antilinear planes with the same form as before: these planes commute with \(P\) in the alternating pairing and account for all four remaining dimensions.

Before the upper projection, the ordinary projector on the physical vectors intertwines these two plane actions, and \(P\) acts trivially after the logarithmic correction. Indeed for \(\Delta>0\) the weighted lower block has depth \(b+\Delta\) and is ordinary. The two diagonal antilinear planes act by the physical Weyl operators, with the off-diagonal upper fixed vector retained. At \(\Delta=0\) use the lower-plane invariants above; Lemma~\ref{calcs:B2.6} fixes this plane and identifies its orthogonal quotient with the diagonal planes. In both cases take all vectors on the two diagonal planes, keeping the inner vector fixed. The ordinary projection intertwines these actions since grade \(b\) normalizes the ordinary character, and is nonzero by the value at 1. In particular the radical translations are trivial and the resulting full grade-\(b\) action is the regular Heisenberg model on
\(\mathcal V_A=M_4(k)/k[\bar A]\)
tensored with a multiplicity space. The projected plane space just described is its \(P\)-invariant model times a single multiplicity vector, by irreducibility of the two plane translations.

For \(R=g(M)\) put \(u=g(\bar s)\in k_E^\times\). Its chart reduction is linear lower triangular with both diagonals \(u\). It preserves \(P\), acts by the two rotations \(u/u^\sigma\) on \(P^\perp/P\), and has determinant 1 on the image of \(P\). Indeed the strict lower antilinear component rotates by \(u/u^\sigma\) of norm 1, and the linear components have unipotent action. By the Levi and shear formulas of Proposition~\ref{calcs:B1.7}, restriction of the full Weil action on the \(P\)-fixed model is precisely these two plane actions. One may choose a symplectic splitting at \(P\): a transformation fixing \(P\) pointwise and inducing identity on its orthogonal quotient acts trivially on the invariant model. In a basis beginning with \(P\) it preserves the Lagrangian obtained by adding any Lagrangian of the quotient, with triangular determinant 1, and fixes the corresponding line while commuting on the invariant model with all quotient translations. This proves the restriction statement with its sign.

The physical compact action of \(R\) on the same plane space is \(\Xi(R)\) times exactly those rotations. For \(\Delta>0\) its normalized reduction is scalar over \(k_E\) on the physical lattice, giving determinant 1 on the upper off-diagonal line over \(k_E\) viewed over \(k\). For \(\Delta=0\) use Lemma~\ref{calcs:B2.6} and the lower-plane invariants, again with determinant 1 there. The inner action is the field label, with the unramified even or zero inner representation acting scalarly at a residue scalar. The ordinary projector commutes with \(R\), so the multiplicity vector has eigenvalue \(\Xi(R)\) after removing the full Weil action. This proves the endpoint law also on the subsequent upper projection. The strictly upper digit space gives a Lagrangian: upper products have zero trace against the Hessenberg coefficient, and no nonzero centralizer element can kill the cyclic first vector. The Whittaker functional and projected vector therefore use exactly its fixed line as in Proposition~\ref{calcs:B1.7}, normalized by their pairing at 1.

\proofstep{4}{Evaluation and arithmetic at or below the outer level}\hypertarget{proofstep:603503}{}  At disjoint equality the remaining unit-chart proof in Proposition~\ref{calcs:B1.7} now applies literally. For clarity, the two properties of a degree-four field used in its finite calculation are the centralizer dimension and the absence of a nonzero multiplier with last row zero. Both hold for this cyclic coefficient: the last covector is cyclic for the same Hessenberg reason as the first vector. Thus the intersection with \(\iota(M_2(k))\), the five pairings and both determinants of \eqref{eq:calculation-28}--\eqref{eq:calculation-29} are unchanged. They use only the polynomial division identities and invertibility of the two endpoints. The result is the first line of \eqref{eq:calculation-22} with the additional factor \(\chi_{k_{E'}}(\overline{f(X)})\) at even level, exactly converting the compact test label to the arithmetic label. At odd level there is no such factor.

At lower depth use the same comparison to \(1\boxplus1\) as the last part of Proposition~\ref{calcs:B1.7} when \(m\) is even. The reduction of \(g\) is \(Z^2\), so the two quartic chart bases differ by an integral upper unipotent congruent to identity and have the identical upper, logarithmic and endpoint Weil operators. The extra field ratio is principal. On the test the weighted diagonal depths \(b\) and lower depth \(b+m-\lceil t\rceil\) suffice for the ordinary lower action, including the ramified test. Its residual correction and projector cross term are therefore precisely those of Proposition~\ref{calcs:B1.7} with \(\bar G=E_{21}\). Hence, with the notation of Proposition~\ref{calcs:B1.6}, at these lower tests
\begin{equation*}
\fitmath{.987\linewidth}{\frac{w_m(\Pi\times\tau)}{w_m(\Pi)^2}
 =\Xi(M^2/g(M))\lambda_\tau(f(X))^{-1}
                              \phi_m(-4\Tr_{E'/F}X).}
\end{equation*}
At odd level this follows as well from the first line of \eqref{eq:calculation-22} and its ordinary scalar shell (or take the same principal-series comparison).

Arithmetically, at disjoint equality the test is unramified quadratic in its inducing field, so there are two Tate factors over \(L\) with unit endpoints \(M-X_i\) for conjugate \(X_i\), and the induction constant is squared. For \(L/E\) unramified both endpoint reductions lie in \(k_E^\times\). At even \(m\) the two middle sums are both \(-1\), by the trace-form calculation over \(k_E\); at odd \(m\) there is no middle sum. The extra field-label correction is trivial on these residues. For \(L/E\) ramified both heights are \(2m\). The product of their normalized middle sums is \(\chi_{k_E}(g(\bar s))\): the two quadratic coefficients are \(\bar s-\bar X_i\) times the same nonzero scalar, and \(-1\) is a square in \(k_E\). To see the precise middle law, write \(u\in\pp_L^m\). For any level-\(m\) character on \(E\) the quadratic-log norm identity uses \(\Tr_{L/E}(u-u^2/2)\) modulo \(\pp_E^{m+1}\), since cubic terms have \(L\)-order \(3m\ge 2m+1\). The rank-two inner coefficient is ordinary on this group since \(j\le m\), and its own square trace is invisible since \(r<2m\). Thus the quadratic Tate coefficients stated above are obtained with the same fixed additive scaling. Their product cancels precisely \(\nu(g(M))^{-1}\). In either case the remaining product of endpoints and trace terms is the asserted compact formula: \(\prod_i(M-X_i)=g(M)\) and the test norm endpoint is \(f(X)\). The induction constant squared is 1 since the permutation determinant at \(-1\) is 1 (for ramified inner field use \(\omega_{L/E}(-1)=1\)).

For lower \(t<m\) compare as in Proposition~\ref{calcs:B1.6}, Proposition~\ref{calcs:B1.7} on \(L\otimes_F E'\) with the test inducing character replaced by 1. With component ramification degree \(c\) over \(F\), use initial depth \(\lfloor cm/2\rfloor+1\) and residual depth \(\lceil cm/2\rceil\). The component is tame, \(c=1\) or 2. The test is ordinary on the entire residual group since \(2\lceil cm/2\rceil>ct\) and trace to \(E'\) is in its ordinary range; the norm error is trivial by the same strict inequality. The common source character need only be ordinary on the initial group, which follows by trace and norm from \(\mu\) and the lower inner label. The endpoint ratio \(g(M)/M^2\) is principal, so the rectifier does not enter. The reference contributes \(w_m(V)^2\omega_{E'/F}(N_{L/F}M)^{-1}\) by the tame endpoint, and \(f(X)/f(0)\) is principal with \(f(0)=N_{L/F}M\). The central test character and the scalar comparison of Proposition~\ref{calcs:B2.9} now give exactly the displayed ratio.

\proofstep{5}{Quadratic tests above the outer depth}\hypertarget{proofstep:608147}{}  We apply Proposition~\ref{calcs:B1.6} at integral \(t>m\) and its divided chart at half-integral \(t>m\), with \(\ell=\lceil t\rceil\), \(d=\ell-m\), \(\alpha=\pi^d M\). In place of regular monomial weights the adapted polynomial basis
\(1,\ \alpha,\ g_{\pi^d s}(\alpha),\ \alpha g_{\pi^d s}(\alpha)\)
has weights \(0,d,2d+\Delta,3d+\Delta\) on the physical basis, with 1 subtracted from the last two weights in the divided chart. The integral upper unipotent change to the test polynomial preserves the auxiliary chain when divided since the two pairs of coefficients are in \(\pp_F\). The comparison to the monomial basis here takes place in the chart: at integral higher level this upper change from the adapted polynomial to monomials is congruent to identity. The lower-factor estimates of Proposition~\ref{calcs:B1.6}, Proposition~\ref{calcs:B1.7} are therefore unchanged or improved. In particular when \(m=2b,\ell=m+1\) in the divided chart, the entries of depth \(b\) from an auxiliary weight-0 column to a weight-1 row acquire at least one physical weight, and entry 32 already has depth \(b+1\). Thus the full lower action required there is ordinary. The higher integral residue polynomial is \(Z^4\), giving the same even-test correction as the spherical reference. The source field endpoint after any indicated division is a ground unit times a principal unit, so acts scalarly also for the boundary Jordan reduction. Indeed its difference from its ground constant is divisible by \(\pi\) in the physical matrix order in both charts, including the divided expression \(g(\alpha)/\pi\). The test endpoint ratio is principal. This gives the second line of \eqref{eq:calculation-22}, including scalar-leading tests.

For its arithmetic counterpart the reference \(\Ind_{L/F}\nu\) is tame of determinant 1 by the rank-two central character and induction in stages. We use strict tame stability as in Proposition~\ref{calc:308i}. On a component of \(L\otimes_F E'\) with ramification degree \(c\), the initial and residual depths are \(\lfloor ct/2\rfloor+1,\lceil ct/2\rceil\). The source is ordinary already at the latter depth since \(2\lceil ct/2\rceil>cm\) and the trace to \(E\) is in its ordinary range; for a ramified inner field the trace to \(L\) also lies at or above \(j\). Thus the same endpoint subtraction as Lemma~\ref{calcs:B2.11} gives the compact ratio, with the tame rectifier trivial on the endpoint ratio. The disjoint or unequal leading polynomials give conductor \(8(1+\max(m,t))\) by the comparison used in Proposition~\ref{calcs:B1.6}; the tensor has the same single slope and trivial Euler factors, as does the dual. Additive scaling, generic nonsupercuspidal tests and common scalar translates follow as there using Proposition~\ref{calcs:B2.9}.

\proofstep{6}{Comparison on the unramified inner family}\hypertarget{proofstep:610974}{}  When \(E/F,L/E\) are both unramified, Proposition~\ref{calc:255ex} supplies the matching comparisons at odd \(m\), and Lemma~\ref{calcs:B2.16}, Lemma~\ref{calc:255fk} supply them at even \(m\). Together with Proposition~\ref{calcs:B2.9} and the nonmatching calculation here this gives the determinant, individual standards and every rank-two comparison on this family and its scalar translates, with the two-sided map of Proposition~\ref{calcs:B2.9}. For \(L/E\) ramified the matching comparison is a separate problem.
\end{proof}

\begin{lemma}[Nonmatching tests with two ramified quadratic fields]\label{calcs:B2.19}\label{calc:255fu}
For the repeated quadratic construction with ramified outer base and ramified inner field in odd residue characteristic, every individual quadratic factor agrees at unequal depths and disjoint equal-depth leading data. The two permitted induction corrections preserve these factors, the scalar factors, and the determinant.
\end{lemma}
\begin{proof}
Take \(E/F,L/E\) both ramified quadratic. Let \(m=2b-1\) be the outer level over \(E\), so \(D=m/2\). Take odd \(r<2m\) for the ramified inner label over \(L\) as in Proposition~\ref{calc:255fo}, \(j=(r+1)/2\), \(\Delta=m-j\ge0\), \(H=a+\beta\), \(\Xi=\Xi_r(\mu\circ N_{L/E})\). By Proposition~\ref{calc:255ew} the quartic label is \(\Xi\nu\), with \(\nu\) the inner tame rectifier times \(\xi_E\circ N_{L/E}\). On residue units of \(L\) this is the quadratic character of \(k^\times\) because the second factor is trivial on squares. We prove the individual signs at unequal depths and disjoint equality.

\proofstep{1}{Compact coefficient and period-two upper law}\hypertarget{proofstep:612621}{}  We use the same supported coefficient at determinant valuation zero as in the ramified inner argument of Proposition~\ref{calcs:B2.18}, now by Proposition~\ref{calc:255ev}. On \(J_r^0\) the character is the compact inner character times \(\mu\circ\det_E\), and on the full period-two ordinary group of grade \(b\) it is the character at \(H\), because \(2b-1=m\ge j\). The field unit part thus has its label \(\Xi\). In calculations below one may also translate by powers of the uniformizer of \(E\) using its normalizer arrow in Proposition~\ref{calcs:B2.8}. For example \(H\) itself is a power of this uniformizer times a field unit in \(L\), so the scalar integral there gives
\(w(\Pi)=\Xi(H)^{-1}\psi(\Tr_{L/F}H).\)
To verify the upper law use the flag of \(1,H,g_a(H),Hg_a(H)\), unchanged by the ground rescalings below. The four \(L\)-orders are distinct modulo 4 since the two pairs have opposite parity and within each pair the orders differ by \(2m\). In the comparison flag \(1,a,g_a(H),a g_a(H)\) the change to the first basis differs from identity by an operator shifting the \(L\)-chain by at least \(2m-r=2\Delta+1\), from replacing \(a\) by \(H\) in the two columns. For an upper increment \(Z=Z_0+Z_1\) the antilinear part is of period-two grade at least \(b\), hence of \(L\)-chain shift at least \(2b-1\). The linear part lies in \(\frP_B^j\) by the fixed first vector as before. Conjugation errors from the basis change thus have \(L\)-chain shift at least
\(\min(j,2b-1)+2\Delta+1=2b+\Delta\ge2b,\)
sufficient for period-two grade \(b\). In the \(E\)-basis \(1,Q\), with \(Q\) any \(E\)-multiple of \(g_a(H)\) of \(L\)-order 1, both diagonals and the lower-left entry of \(Z_0\) have \(E\)-depth at least \(b\). Indeed in the comparison flag the lower block vanishes and the diagonal blocks kill their first vectors. On the second line the flag generator can differ from \(Q\) by an \(E\)-scalar, which does not affect this bound since the error preserves every \(E\)-ideal up to the stated shift. Hence the determinant argument of Lemma~\ref{calc:308l} applies: the inner square trace vanishes by \(2j=r+1\), the antilinear square by \(2b=m+1\), and the upper square has zero Hessenberg trace. This gives the raw upper character.

All projection and unit-cell estimates of Lemma~\ref{calcs:B2.11} now apply with the inner depth \(r/2\) in place of its integer \(r\). Here are the weight checks. With \(\ell=\max(b,\lceil t\rceil),\ d=2\ell-m\), \(\alpha=\pi^\ell H\), the polynomial basis \(1,\alpha,g_{\pi^\ell a}(\alpha),\alpha g_{\pi^\ell a}(\alpha)\) has grades measured in half of \(L\)-orders
\begin{equation*}
\fitmath{.987\linewidth}{0,\quad d,\quad 2d+m-r/2,\quad 3d+m-r/2.}
\end{equation*}
The four orders are distinct modulo 4, so the corresponding chain estimates hold entrywise. For the divided chart subtract 2 from the last two grades. The differences from auxiliary grades \(0,1,0,1\) are nondecreasing since \(d\ge1\) and \(m-r/2\ge1/2\). Therefore a lower factor at auxiliary grade \(\ell\) shifts the \(L\)-chain by at least \(2\ell\), sufficient for period-two grade \(b\). In the higher integral chart the undivided grades are increasing and the integral lower depth \(\lceil\ell/2\rceil\) suffices for the same reason. The upper polynomial change is the one of Lemma~\ref{calcs:B2.11}. In the lower divided chart its weighted test cuts use only the auxiliary groups and test coefficient, so its row, column and transvection arguments still give the same ordinary cells. The endpoint after division by \(\pi\) is a field unit by disjointness or unequal depths. At higher tests the middle-digit comparison uses the identical vanishing reduced polynomial coefficients and the spherical reference. Thus the two formulas \eqref{eq:calculation-30}, \eqref{eq:calculation-31} hold compactly with \(L,H\) in place of its quartic field and coefficient, as in Lemma~\ref{calcs:B2.11}.

\proofstep{2}{Arithmetic comparison by tame stability}\hypertarget{proofstep:616630}{}  The reference \(\Ind_{L/F}\nu\) is tame of determinant 1 by the central character and induction in stages. On \(\mathcal C=L\otimes_F E'\) for test field \(E'\), every component has ramification degree 4 over \(F\) and is unramified over \(L\). At \(t>D\) the subtraction on levels \(2t+1,2t\) of Proposition~\ref{calcs:B1.9} applies: \(2t>m\) places the lifted source in its ordinary range on the residual group, and the endpoint ratio is principal. This gives \eqref{eq:calculation-31} by strict tame stability. At \(t<D\) compare to the trivial inducing character as in Lemma~\ref{calcs:B2.11}, now starting at level \(m+1\), with residual level \(m\). The source has break \(2m\), and the test is ordinary on that residual group by \(4t<2m\) and tame trace and norm. The endpoint ratio is principal and any source middle term is common. This gives \eqref{eq:calculation-30}, using the square of the displayed scalar factor and the usual central test correction.

At disjoint equality use the same reference and shell, with \(X\) the negative test coefficient at the unscaled character. Write \(u_0,w_0\in k^\times\) for the distinct normalized squares of source and test. On the residue algebra of \(\mathcal C\) over \(k\), split or quadratic, \(z_0=\overline{X/H}\) satisfies \(z_0^2=w_0/u_0\) and its two conjugate values are opposites. The ratio of the normalized residual quadratic sums is
\begin{equation*}
\fitmath{.987\linewidth}{\chi_k\big(N(1-z_0)\big)=\chi_k(1-w_0/u_0).}
\end{equation*}
Indeed the middle quadratic-log coefficients differ by the factor \(1-z_0\), and this is a unit. For both degree-two lifts from the ramified quadratic fields the norm logarithm on grade \(m\) is the trace of \(u-u^2/2\) to the required precision, since \(3m\ge2m+1\) and the linear trace has grade at least \((m+1)/2\). Any unramified part preserves this identity. The lower inner label is ordinary there and its quadratic term invisible since \(r<2m\). This proves the asserted Gauss ratio component by component. Now \(g(H)/H^2\) reduces to \(1-w_0/u_0\), so the extra source factor \(\nu(g(H)/H^2)^{-1}\) cancels exactly this sign. The test ratio \(f(X)/f(0)\) reduces to \((1-w_0/u_0)^2\) as in Lemma~\ref{calcs:B2.11}, so there is no remaining test residue correction. The same norm and central factors as in Lemma~\ref{calcs:B2.11} give \eqref{eq:calculation-30}. Conductors, Euler factors, additive scaling and scalar translates work as in Proposition~\ref{calcs:B2.18}. This comparison does not distinguish the two choices of \(\xi_E\) at a uniformizer.

Together with Proposition~\ref{calc:255ex}, Proposition~\ref{calcs:B2.18} this covers the nonmatching tests on both repeated quadratic rows. The matching cases for a ramified inner field remain to be checked for both bases. In particular, if the parameter on either ramified inner family is multiplied over \(E\) by the unramified quadratic, all scalar and nonmatching comparisons above persist. For scalars the inner rank-two conductor at the relevant large break is even, as is the extra additive-character exponent in dimension two. For a nonmatching quadratic tensor over \(E\) the dimension is four and the conductor is even by the single break (an integer or half-integer in \(E\)-numbering). The determinant is unchanged, and this translation is invertible and preserves the ramified inner row.
\end{proof}

\begin{proposition}[The unramified correction at lower matching depth]\label{calcs:B2.20}\label{calc:255fw}
Let the outer quadratic base be unramified, the inner field ramified, and the outer level odd. At matching perturbations below the inner depth, the arithmetic induction must use the unramified quadratic twist of the recovered inner representation. This correction gives the individual signed comparison and preserves determinants, scalar factors, and all nonmatching comparisons.
\end{proposition}
\begin{proof}
In Proposition~\ref{calc:255eu} keep the positive Cartan normalization. Let \(E/F\) be unramified quadratic and \(L/E\) ramified quadratic. With the compact partner \(\pi_2\) already fixed, the present arithmetic partner \(\Ind_{E/F}\rec_2(\pi_2)\) gives the opposite sign at the matching tests below. We use instead
\begin{equation}\label{eq:calculation-43}
\fitmath{.86\linewidth}{\Ind_{E/F}\rec_2(\pi_2\epsilon_E),
           \qquad \epsilon_E(x)=(-1)^{v_E(x)}.}
\end{equation}
Here and below a character on the linear group is via determinant. This preserves the determinant, scalar factors and nonmatching comparisons. Indeed the scalar endpoint determinants in Proposition~\ref{calcs:B2.7} have even valuation. For a nonmatching quadratic test the change is by the unramified twist \(\epsilon_E\circ N_{L/E}\) of the quartic label. Equivalently, over \(E\) the twist of the tensor is unramified quadratic, with even conductor \(4(1+\max(m,t))\) and even rank, so has trivial effect. The twist fixes every unramified-inner parameter by induction from the unramified quadratic extension of \(E\). It preserves scalar orbits and the inverse since it is involutive.

First assume \(m=2b-1\) odd. Write \(r=2j-1\) for the inner level measured over \(L\), \(1\le j\le m\), and take a matching test with Weil character \(\eta=\mu^{-1}\zeta\) and \(h=\Sw\zeta<j\). We use \(s,M\) as in Proposition~\ref{calc:255fo}, \(A=s-\pi^m C_\zeta\) as in Proposition~\ref{calcs:B2.12}, and put
\begin{equation*}
\fitmath{.987\linewidth}{d=m-j,\quad z=\pi^d,\quad Y=g_A(M)/z,\quad
         B=f(A)/z^2,\quad n=\lceil j/2\rceil .}
\end{equation*}
Then \(M-A\) has \(L\)-order \(2d+1\), \(M-A^\sigma\) is a unit, \(Y\) is a uniformizer of \(L\) and \(v_E B=1\). The basis \((1,M,Y,MY)\) is physical. The upper-law proof for ramified inner field applies here with \(Y\) in place of \(Q\); the adapted \(E\)-basis is \((1,Y)\). In the polynomial identity of Proposition~\ref{calcs:B2.12}, the affine coefficients \(a_i\) have depth at least \(d+1\) and \(b_i'\) at least \(2d+1\). Indeed pair the roots in the two discs over \(A,A^\sigma\) into two quadratics, each with coefficients differing from \(g_A\) by valuation at least \(d+1/2\), then divide their product as in Proposition~\ref{calcs:B2.12}. Hence the upper factor \(U\) is integral and identity on reduction.

\proofstep{1}{The adjacent-lattice coefficient}\hypertarget{proofstep:623034}{}  Apply the \hyperlink{matrix-transport-polarized}{transport identity} to the inner vectors and functionals supported on \(J_r\) as in Proposition~\ref{calcs:B2.18}. The outer polarized matrix coefficient, normalized at 1, has support in \(N J_r N\), where \(N=K_b^{(4)}\). At \(Y^{-1}\) its value is
\begin{equation}\label{eq:calculation-44}
\fitmath{.86\linewidth}{q^{-1}\Xi(Y)^{-1}.}
\end{equation}
Indeed multiplication by \(Y\) has inner elementary divisors \((0,1)\), and outer elementary divisors \((0,0,1,1)\). The inner coset has \(q^2\) right translates, the outer \(q^4\), by the two coincident-grade root counts. In the detection pairing of Proposition~\ref{calcs:B2.5} the inner kernel value is 1 and the outer one \(q^{-1}\) by Proposition~\ref{calcs:B2.7}, also for the inverse coset. Thus \(q^4 q^{-1}\) times the outer coefficient equals \(q^2\) times the inner one. The same statement holds on adjoining a true linear diagonal in \(U_B^j\), since its unit action is the actual inner character.

When passing to the Whittaker function in \eqref{eq:calculation-44} there is an extra upper-intersection volume to check. Write \(\frP_L^i\) for the full \(F\)-linear lattice shifts in the \(L\)-chain, so that \(N\) and \(Y^{-1}NY\) lie in \(1+\frP_L^m\). At determinant valuation \(-2\), multiplication of the matrix support on the right by \(Y\) gives \(N J_r^0 (Y^{-1} N Y)\). If an upper unipotent belongs to this product then fixing the first vector forces its field multiplier into \(U_L^j\). More precisely this product has the same upper intersection as \(N J_r^0\). In the \((1,Y)\) linear basis a member of \(Y^{-1} N Y\) has block depths
\(   \left(\begin{smallmatrix}b&b+1\\ b-1&b\end{smallmatrix}\right)\)
for its increment, and this inclusion holds also in the physical basis by writing the matrix of \(Y\) there (lower-left identity, both right blocks divisible by \(\pi\)). The sole possibly new digit is in the lower-left block at depth \(b-1\). Write the product in the given order as \(n_1 x n_2\),
where \(x\in J_r^0\), and let \(T\) be the lower-left block
of \(n_2-I\) modulo \(\pi^b\). In the linear basis the
lower-left block of the product is congruent to
\(x_{21}+x_{22}T\) modulo \(\pi^b\). Indeed the other blocks
of \(n_2-I\) and the whole of \(n_1-I\) vanish there.
The reduction of \(x\) is lower triangular with \(x_{22}\) a unit.
After the first-vector cut the product differs from identity
by a shift of at least \(j\) on the \(L\)-chain. Thus changing
to the physical basis alters the increment by a shift of at
least \(j+2d+1\ge 2b\), invisible modulo \(\pi^b\).
For an upper element the block must vanish. Since \(x_{21}\)
is linear, \(T\) is linear modulo \(\pi^b\) as well.
Lift it to an \(E\)-linear lower transvection. Its shift is
at least \(2b-1\ge j\), so it belongs to \(U_B^j\), and after
removing it the last factor belongs to \(N\). As \(J_r^0\)
normalizes \(N\), the product belongs to \(N J_r^0\).
The reverse inclusion follows by taking \(n_2=1\).
This proves equality of the two upper intersections. The character there agrees by the physical upper law. Thus \eqref{eq:calculation-44} is also the Whittaker value, with its stated right eigenvalues on \(J_r^0 N\) whenever those unit factors are applied to the chosen vector.

\proofstep{2}{Field-unit support of the two integrals}\hypertarget{proofstep:625996}{}  The detector puts the column in \((\pp^b)^2\), of volume 1, with trivial upper character. We first determine the determinant shell. In the direct integral the last covector is fixed. In the dual integral multiply on the right by \(M_Y\) and use
\[
 P_0(g')M_Y=\diag(I,-g'M_B)U.
\]
The first vector is then fixed. Left upper unipotents preserve the respective conditions.

In both cases start with the full support \(NJ_rN\), translated on the right by \(Y\) in the second case. Each resulting operator is of the form
\[
 x=\lambda(1+C),\qquad \lambda\in L^\times,\quad C\in\frP_L^j.
\]
Indeed field multipliers normalize every lattice shift and \(m\ge j\). If \(x\) fixes \(1\), then \(\lambda^{-1}-1=C(1)\in\pp_L^j\). If the last covector is fixed and \(\lambda\ne1\), apply it to
\[
 (x-1)((\lambda-1)^{-1}MY)
   =MY+\lambda C((\lambda-1)^{-1}MY).
\]
Unless \(\lambda\in U_L^j\), the second term has order at least
\(v_L(MY)+j+v_L(\lambda)-v_L(\lambda-1)>v_L(MY)\).
Its last coordinate belongs to \(\pp_F\), since the two pairs of the physical basis give residue bases at orders zero and one. This contradicts the vanishing of the last coordinate of the sum. Thus in either case \(x\in1+\frP_L^j\), before any restriction to the unit part of \(J_r\).

Taking diagonal blocks gives \(g\) and \(-g'M_B\) in the left upper unipotent group times \(K_n^{(2)}\), since the diagonal shifts are \(n\) and the internal upper factor of \(U\) normalizes this group of principal units. Choose representatives in the test torus times \(K_b^{(2)}\). Right multiplication by \(-M_B\) preserves the left quotient measure and \(M_B\) normalizes \(K_b^{(2)}\). The last row of a torus multiplier in \((1,A)\) determines the multiplier integrally, so the cut on its difference from identity is exactly \(U_E^n\). Conjugating the representatives by \(M_B\) also preserves their compact set and its measure. Hence one may use \(g=k'\) and \(g'=-M_B^{-1}k'\), respectively, with the same cells \(k'\in M_u^A K_b^{(2)}\), \(u\in U_E^n/U_E^b\), and the same upper-intersection volume.

We use the exact identity
\(P_0(-M_B^{-1}k')=U M_Y^{-1}\diag(k',I).\)
The ordinary right traces cancel by the upper-left coefficient \(G\). The toral diagonal differs from the true \(E\)-diagonal \(D_0=\diag_E(u,1)\) by depth \(n+d\ge b\). This comparison uses that the physical change differs from identity by depth at least \(d\), and \(A-s\) has depth at least \(d+1\). To omit the inverse diagonal in the ordinary trace use \(2n+2d\ge m+1\) and the first-commutator cancellation of \eqref{eq:calculation-40}, now for the full basis change: \(D_0\) commutes with multiplication by \(s\), and \(M-s\) has matrix depth at least \(d\). For \(d=0\) simply use \(2n>m\). Thus the common toral summand is
\(\zeta(u)\psi_E(-C_\zeta(u-1))=1\)
since \(2n\ge j>h\). The dual determinant has \(|\det g'|^{1/2}=q\), canceling \eqref{eq:calculation-44}. The test compact label on \(B\) is \(-\eta(B)\) since its level is odd and \(v_E B=1\). The JPSS factor \(\omega_\tau(-1)^3\) cancels the central minus in \(-M_B^{-1}\), and the two upper phases are as in Proposition~\ref{calcs:B2.12}. The determinant weight here is for the unscaled column, giving exponent \(s_{\rm RS}\) in the dual integral as in Proposition~\ref{calcs:B2.12}. Restoring the middle root gives
\begin{equation}\label{eq:calculation-45}
\fitmath{.86\linewidth}{w_m(\Pi\times\tau)=
        -\Xi(zY)^{-1}\eta(z^2 B)^{-1}
              \phi_m(2\Tr_{L/F}M-4\Tr_{E/F}A).}
\end{equation}
\proofstep{3}{Arithmetic comparison from rank-two standards}\hypertarget{proofstep:628714}{}  Before \eqref{eq:calculation-43}, induction over \(E\) gives exactly the product of the two standard factors of \(\pi_2\eta\) and \(\pi_2\eta^\sigma\) at \(\phi_{m,E}\); the quadratic induction constant occurs to the fourth power. The lower factor has the single ordinary dual shell at \(M-A\) on \(U_B^j\), with label \(\Xi_r(\zeta\circ N_{L/E})\). Its determinant weight cancels the self-dual volume: with \(q_E=|k_E|\) they are \(q_E^{-(2d+1)}\) and \(q_E^{2(m+1)-(2j+1)}\), respectively. The higher one has the single ordinary dual shell at \(M-A^\sigma\) on \(K_b^{(2)}(E)\), and the actual inner field character times the test norm character. Thus the product is the displayed expression without the minus, by the two norm identities of Proposition~\ref{calcs:B2.12}. Twisting by \(\epsilon_E\) changes only the lower endpoint, of odd determinant valuation, proving precisely \eqref{eq:calculation-45}. The spectral correction is \(4d+2\), from the middle weight and \(v_F\det M_B=2\). This gives conductor \(8+4(m+j)-2\), also the arithmetic conductor from inner depths \(m,j-1/2\); Euler factors are trivial.

We use \eqref{eq:calculation-43} for the unramified base from now on. It is the same change for every positive outer level and both choices of the top root. The parameter map for that base is now the map of Proposition~\ref{calc:255ew} composed with the indicated involution before induction. On the unramified inner family it gives the same isomorphism classes, so Proposition~\ref{calc:255ex}, Lemma~\ref{calc:255fj}, Lemma~\ref{calc:255fk} still apply there. At \(h\ge j\) on this ramified inner family both summands have even conductor and the choice is invisible.
\end{proof}

\begin{lemma}[Lower matching tests over a ramified base]\label{calcs:B2.21}\label{calc:255fx}
For ramified outer and inner quadratic fields, use the inverse of the test representation's tame rank-two correction in the outer induction. Then the compact and arithmetic factors agree for every matching perturbation below the inner depth. This choice preserves the preceding determinant, scalar, and nonmatching comparisons.
\end{lemma}
\begin{proof}
We apply Lemma~\ref{calc:255fu}, \(E/F,L/E\) both ramified quadratic, \(m=2b-1,\ r=2j-1<2m,\ \Delta=m-j\). Write the compact test label on \(E\) as \(\theta=\mu^{-1}\zeta\), with \(h=\Sw_E\zeta<j\) (use zero for a tame character), and the test representation's inducing character as \(\theta\xi\). Here \(\xi\) is the tame rank-two correction of Proposition~\ref{calcs:B2.13}. The choice in Proposition~\ref{calc:255ew} for this row is
\begin{equation}\label{eq:calculation-46}
\fitmath{.86\linewidth}{\xi_E=\xi^{-1}.}
\end{equation}
It gives the signed comparison for every such test.

First, \(\xi\) is fixed by the oriented top digit. Indeed \(\xi\) is quadratic on residue units, and for the test coefficient \(-a+C_\zeta\) of order \(-m\) its value is \(\lambda_{E/F}(\psi_F)\). This follows by comparing the rank-two compact single shell with the ordinary Tate shell of its inducing character at the same coefficient, as in Proposition~\ref{calcs:B2.13}. More explicitly the compact shell on the two-period chain at grade \(b\) gives \(\theta(-a+C_\zeta)^{-1}\psi_E(-a+C_\zeta)\), and the induced shell has the extra factor \(\lambda_{E/F}\xi(-a+C_\zeta)^{-1}\). The coefficient is fixed modulo principal units as \(h<m\). Its valuation is odd and \(\xi|_{F^\times}=\omega_{E/F}\), so this fixes \(\xi\) uniquely, including the value on a trace-zero uniformizer. In particular \eqref{eq:calculation-46} satisfies the square constraint in Proposition~\ref{calcs:B2.9}. The rule transports by conjugation on changing the chosen root. Lower scalar twists preserve the top digit.

We use the scaling and polynomial notation of Proposition~\ref{calcs:B2.13}, in particular \(s=\pi^b a,\ M=\pi^b(a+\beta),\ A=s-\pi^b C_\zeta,\ \phi_b=\psi_F(\pi^{-b}\cdot)\), and set
\begin{equation*}
\fitmath{.987\linewidth}{\varepsilon=\Delta\bmod2,\quad z=\pi^{1+\lfloor\Delta/2\rfloor},
 \qquad Y=g_A(M)/z,\quad B=f(A)/z^2,\quad n=\lceil j/2\rceil.}
\end{equation*}
In \(L\) the two distances \(M-A,\ M-A^\sigma\) have orders \(3+2\Delta,2\). Thus \(v_LY=2\varepsilon+1\) and \(v_E B=2\varepsilon+1\), using the two norm identities in Proposition~\ref{calcs:B2.13}. The compact value is
\begin{equation}\label{eq:calculation-47}
\fitmath{.86\linewidth}{w_b(\Pi\times\tau_\theta)
   =\Xi(zY)^{-1}\theta(z^2B)^{-1}
       \phi_b(2\Tr_{L/F}M-4\Tr_{E/F}A).}
\end{equation}
\proofstep{1}{Whittaker coefficient on period-two lattices}\hypertarget{proofstep:633296}{}  In \((1,M,Y,MY)\) use the period-two weights \(0,1,\varepsilon,1+\varepsilon\). In the comparison basis with \(s\) in place of \(M\), normalize the second \(E\)-line by \(Q=\rho^{-\varepsilon}Y\), for a uniformizer \(\rho\) of \(E\). Its \(L\)-order is 1. The difference of the change from identity gains \(2\Delta+1\) on the \(L\)-chain, so preserves the period-two lattices. The proof of the upper law in Lemma~\ref{calcs:B2.19} applies, since the flag obtained by subtracting the affine difference of the two quadratics is unchanged. The coefficient is \(M\) in the scaled character. With \(N\) the grade-\(b\) period-two group, the coefficient supported on \(N J_r N\) has value at \(Y^{-1}\)
\(q^{-1/2}\Xi(Y)^{-1}.\)
Indeed multiplication by \(Y\) has \(E\)-elementary divisors \((\varepsilon,\varepsilon+1)\), so Proposition~\ref{calc:255ev} has inner and outer coset counts \(q,q^2\) and outer kernel \(q^{-1/2}\), also on the inverse arrow. We apply the pairing of Proposition~\ref{calc:255es} as in Proposition~\ref{calc:255fw}. The scalar \(\rho^{\varepsilon}\) is a normalizer arrow.

This value survives upper averaging. At the determinant valuation of \(Y^{-1}\), multiplying the support on the right by \(Y\) gives \(N J_r^0 (Y^{-1}NY)\). Both outside groups have \(L\)-shift at least \(2b-1=m\ge j\). In the normalized linear basis \(1,Q\), conjugating \(N\) by \(Y^{-1}\) allows one extra digit in the lower-left block, at period-two grade \(b-1\), all other blocks having grades at least \(b\). This follows from \(Q\) a uniformizer, whose multiplication matrix has lower-left entry 1 and right column in \(\pp_E\), with upper-right entry of order 1. This description applies to the antilinear part as well, by applying \(\sigma\) to the input matrix. The reduction of \(J_r^0\) is lower triangular, hence it preserves the line of extra blocks. An upper element in the product fixes the first vector, forcing the field factor into \(U_L^j\). Changing from the physical basis to the comparison basis then costs at least \(j+2\Delta+1=2b+\Delta\) in \(L\)-shift on the increment. The lower-left block therefore vanishes modulo period-two grade \(b\). Any extra digit used to cancel a linear lower-left entry is itself linear and belongs to \(U_B^j\) since \(2b-1\ge j\). Here \(U_B^j\) denotes the inner chain group as in Proposition~\ref{calc:255fo}. Thus the upper intersection and its character are exactly those at identity.

In the division of \(f\) by \(g_A\) use the notation of Proposition~\ref{calcs:B2.12}. Pair roots in the two discs through \(A,A^\sigma\), whose distances have \(E\)-order \(\Delta+3/2\). Over the splitting field each quadratic error has constant and linear coefficients of orders at least \(\Delta+5/2,\Delta+3/2\), respectively. Dividing their product by \(g_A\) and using integrality of the resulting valuations in \(E\) gives
\begin{equation*}
\fitmath{.987\linewidth}{v_E a_0\ge\Delta+3,\quad v_E a_1\ge\Delta+2,\quad
 v_E b'_0\ge2\Delta+5,\quad v_E b'_1\ge2\Delta+4 .}
\end{equation*}
Thus \(U_{22}-I\) has shift \(\ge\Delta+1\) and the upper block \(J/z\) shift \(\ge1+\varepsilon\). In particular the internal change normalizes the test chain groups.

The polynomial identity gives \(P_0(-M_B^{-1}k)=U M_Y^{-1}\diag(k,I)\). For the support cut one can instead multiply \(P_0(g)\) on the right by \(M_Y\), as in Proposition~\ref{calcs:B2.20}. Use the full-support argument of Proposition~\ref{calcs:B2.20} with the same shift \(j\). Indeed both outside groups have shift at least \(m\), and now the four physical orders are distinct modulo four. Thus the last coordinate of any element of order \(>v_L(MY)\) belongs to \(\pp_F\). This gives the unit shell and the field cut \(U_L^j\) simultaneously. The two diagonal blocks of an \(L\)-shift \(j\) have \(E\)-chain shift \(n\). Stripping upper rectangles leaves the same cuts as Proposition~\ref{calcs:B2.20}, with the internal upper unipotent in the second diagonal block absorbed on the left. The last row and inverse first column of a torus multiplier in \((1,A)\) detect its depth by opposite parities, so the common cells are \(k=M_u^A,\ u\in U_E^n/U_E^b\), times the same ordinary right volume. Multiplication by \(B\) normalizes the test chain group.

The possible cut \(b-\Delta\) is already \(\le n\). The toral diagonal differs from \(\diag_E(u,1)\) by period-two shift at least \(n+\Delta\ge b\), since \(A-s\) has order at least \(2+\Delta\) and the basis change has shift \(\ge\Delta\). In the ordinary error one can omit the inverse diagonal exactly as in Proposition~\ref{calcs:B2.20}, using the first commutator trace against \(s\), \(2n+2\Delta\ge m+1\), and the extra coefficient shift 1. At \(\Delta=0\) one has \(n=b\). Thus both summands reduce to \(\zeta(u)\psi_E(-C_\zeta(u-1))=1\). The detector of Proposition~\ref{calcs:B2.13} uses only the indicated weights and upper-left coefficient. Its column volume is \(q^{-\varepsilon}\) and its right character is trivial. The determinant contributes \(q^{\varepsilon+1/2}\), canceling this and \(q^{-1/2}\). The JPSS central sign, upper phases and middle rescaling of Proposition~\ref{calcs:B2.13} now give \eqref{eq:calculation-47}.

\proofstep{2}{Arithmetic cancellation of the tame corrections}\hypertarget{proofstep:638816}{}  We use the two inner rank-two standards at \(M-A,M-A^\sigma\) over \(E\) with the scaled trace character of conductor ideal \(\pp_E^{m+2}\). Before the two tame corrections the lower one uses the ordinary single shell of the inner group at grade \(j\), since \(h<j\). Its determinant and volume exponents cancel by \(2(m+2)-(2j+1)=3+2\Delta\). The other uses the linear group at grade \(b\), since \(2b-1\ge j\), and \(2(m+2)-4b=2\). Thus by Proposition~\ref{calc:308k} the product is \eqref{eq:calculation-47} times the inverse of
\begin{equation*}
\fitmath{.987\linewidth}{\xi_E(B_1 B_2)\xi(B_1 B_2^\sigma),
       \qquad B_1=N_{L/E}(M-A),\quad B_2=N_{L/E}(M-A^\sigma).}
\end{equation*}
This is 1 by \eqref{eq:calculation-46}, since \(v_E B_2=2\) implies \(B_2^\sigma/B_2\in U_E^1\). The other choice changes the sign because \(v_E B_1\) is odd. The determinant and middle-weight correction is \(2\varepsilon+1+4v_F z=5+2\Delta\), hence conductor \(8b+8-(5+2\Delta)=8+2m+r\), as in Proposition~\ref{calcs:B1.11}, with trivial Euler factors. The sign rule is involutively related to either initial choice in Proposition~\ref{calcs:B2.9} on each oriented orbit, preserving that inverse and the earlier comparisons by Lemma~\ref{calcs:B2.19}.
\end{proof}

\begin{proposition}[Higher matching tests over a ramified base]\label{calcs:B2.22}\label{calc:255fy}
In the setting of Lemma~\ref{calcs:B2.21}, the individual quadratic factors also agree for all higher matching perturbations below the outer level, with the parity factor computed below. Together with the lower matching and nonmatching cases, this proves the full signed correspondence on the repeated stratum over the ramified base.
\end{proposition}
\begin{proof}
Keep Lemma~\ref{calc:255fx} and take \(j\le h<m=2b-1\). We use
\begin{equation*}
\fitmath{.987\linewidth}{d=m-h,\qquad l=h-j,\qquad \Delta=d+l,\qquad
 \varepsilon=d\bmod2,\quad \varepsilon_0=\Delta\bmod2,\quad
 z=\pi^{1+\lfloor d/2\rfloor},\quad n_0=\max(\lceil j/2\rceil,b-d).}
\end{equation*}
The matching sign now equals \eqref{eq:calculation-47} multiplied by \(\omega_{E/F}(-1)^\varepsilon\).

\proofstep{1}{Physical and test lattice chains}\hypertarget{proofstep:640961}{}  Take the physical flag \((1,M,Q,MQ)\) with \(Q=g_s(M)/\pi^{1+\lfloor\Delta/2\rfloor}\) and the test flag \((1,M,Y,MY)\) with \(Y=g_A(M)/z\). Now \(v_L Q=2\varepsilon_0+1,\ v_LY=2\varepsilon,\ v_E B=2\varepsilon\). We use period-two weights \(0,1,\varepsilon_0,1+\varepsilon_0\) and \(0,1,\varepsilon,1+\varepsilon\), respectively. In the physical basis the ramified inner upper law is that of Lemma~\ref{calc:255fu}. The change from the test basis has the form
\begin{equation*}
\fitmath{.987\linewidth}{P=\begin{pmatrix}I&T\\0&\pi^{\lfloor\Delta/2\rfloor-\lfloor d/2\rfloor}V\end{pmatrix}}
\end{equation*}
with \(V\) upper unipotent, \(V-I\) of period-two shift \(\ge d\) on the first pair, and \(T\) of shift at least \(\varepsilon\) on the same pair. Indeed \(Y=\pi^{\lfloor\Delta/2\rfloor-\lfloor d/2\rfloor}Q+t_0+t_1 M\) with \(v_E t_0\ge\varepsilon,\ v_E t_1\ge\varepsilon-1\), by subtracting the two quadratic polynomials and \(v_E(A-s)=1+d\). Thus \(V=I+zt_1 E_{12}\) as in Proposition~\ref{calcs:B2.13}. The effective lower-pair shift is \(2(\lfloor\Delta/2\rfloor-\lfloor d/2\rfloor)+\varepsilon_0-\varepsilon=l\). The test chain of index \(n\) consequently has lattice \(\pp_E^n+\rho^{n+l}\OO_L\). For this equality replace \(M\) by \(s\) in the first and last pair after stripping the integral shear. The error has \(L\)-shift at least \(2\Delta+1-2l>0\) in the weighted basis. The ideal \(\rho^{n+l}\OO_L\) here includes its ground-in-\(E\) part. The element \(Y\) translates the test chain by \(\varepsilon\), since \(\rho^{-\varepsilon}Y\) is a unit in the order \(\OO_E+\rho^l\OO_L\), with inverse in that order. It acts on the physical vector by the field value, using its integral unit part and the normalizer \(\rho^\varepsilon\).

In dividing \(f\) by \(g_A\), the estimates of Proposition~\ref{calcs:B2.13} for the first and second affine terms are still \(2+d,4+2d\) at \(A\). Indeed the two roots through \(s\) are within \(E\)-order \(1+d\) of \(A\), and the other two have the conjugate property. Pairing one from each disc gives the coefficient estimates of Proposition~\ref{calcs:B2.13} over the splitting field and hence over \(F\). Therefore the second change \(PU^{-1}\) has the same bounds, and the two diagonal coefficients and lower-left block \(zE_{12}\) are the ones in Proposition~\ref{calcs:B2.13}.

\proofstep{2}{Projection and toral sums}\hypertarget{proofstep:643363}{}  Project to the ordinary trace character at period-two grade \(b\). This retains the field eigenvalue by the chain translation just proved. After removing the integral upper change, the weighted lower triangular factor of the projector belongs to the physical ordinary group. Its upper rectangle \(X\), of unweighted period-two shift \(b+\varepsilon\), moves left with phase \(\phi_b(zX_{21})\). Thus the projected function retains value 1 and imposes the two row and column cuts of Proposition~\ref{calcs:B2.13}, both at depth \(b-d\) on a test multiplier. The physical support can be tested after stripping this upper rectangle, with the lower factor already ordinary. Apply the fixed covector or fixed vector argument of Lemma~\ref{calcs:B2.21} on the physical flag with \(Q\) in place of \(Y\). Indeed the changes are block upper triangular, so stripping upper rectangles leaves the last covector fixed in the direct case and the first vector fixed in the dual case. This forces determinant valuation zero and gives the cut \(\lceil j/2\rceil\). Conjugating by the upper \(V\) or its dual counterpart preserves the period-two cut. The two cells are \(U_E^{n_0}/U_E^b\) with the common right ordinary volume. Just as in Proposition~\ref{calcs:B2.13} the detector column volume \(q^{-\varepsilon}\) is canceled by the determinant \(q^\varepsilon\).

For the scalar summand calculation compare each stripped physical diagonal with the corresponding \(E\)-linear diagonal \(D_0\) in \((1,Q)\). The discrepancy from replacing the toral block in \((1,A)\) and from the upper unipotent has period-two shift \(\ge n_0+d\ge b\). The physical basis change has \(L\)-shift \(2\Delta+1\), giving the same ordinary bound on its error. To check the trace after dropping \(D_0^{-1}\) in the error as in \eqref{eq:calculation-40}, use the \(L\)-chain. The first commutator paired against \(s(D_0^{-1}-I)\) has trace zero. All terms of order at least two in the conjugating change have \(L\)-shift, with the coefficient, at least \(4n_0+4d+2>2m+2\). Terms using \(M-s\) in place of \(s\) have shift at least \(4n_0+2\Delta+3>2m+2\), since \(2n_0\ge j\). The stated bounds hold also for the second diagonal, since only the internal change on that pair is used. Since the four physical orders are distinct modulo four, a trace at \(L\)-shift \(>4b=2m+2\) is killed. Thus the calculation includes the case \(2n_0=j\) without losing a digit.

The extra upper-shear trace in Proposition~\ref{calcs:B2.12} pairs \(G-V'^{-1}(M_{\rm phys})_{22}V'\) with \(2I-k-k^{-1}\). Here \((M_{\rm phys})_{22}-M_s^s\) has \(L\)-shift at least \(2\Delta+3\), while the second factor has shift at least \(4n_0\). Its leading linear part pairs trivially with the first internal commutator against \(s\). Thus the same estimates justify this second trace. In particular when \(l=0\), one strips the upper shear before making the diagonal calculation in \((1,Q)\).

It follows that the two summands are
\begin{equation*}
\fitmath{.987\linewidth}{\zeta(u)\psi_E(-C_\zeta(u-1)),\qquad
  \zeta(u)\psi_E(-C_\zeta(1-u^{-1}))}
\end{equation*}
as in Proposition~\ref{calcs:B2.12}. In particular \(n_0\le\lceil h/2\rceil\). Averaging on \(U_E^{\lfloor h/2\rfloor+1}\) leaves \(U_E^{\lceil h/2\rceil}\) by the derivatives \(1,u^{-2}\). At odd \(h\) the quotient is 1, and at even \(h\) the opposite nondegenerate quadratic sums on \(k_F\) have quotient \(\omega_{E/F}(-1)\). The endpoint factors, JPSS sign and upper phases are the same polynomial computation as Proposition~\ref{calcs:B2.13}. This proves the asserted compact value.

\proofstep{3}{Ordinary shells and residual Tate sums}\hypertarget{proofstep:646850}{}  The tame corrections cancel just as in Lemma~\ref{calcs:B2.21}, since the second norm still has order 2. The high standard at \(M-A^\sigma\) has the same single ordinary shell. For the other use the inner chain on \(L/E\) at grade \(h+1\) with residual grade \(h\), at \(M-A\). The inner label is ordinary on that residual group since \(j\le h\). To see the normalization, the initial group's annihilator in the additive \(2\)-by-\(2\) matrix space has chain shift \(2(m+2)-1-(h+1)=2+2m-h\), precisely the endpoint shift \(2+2d\) plus \(h\). At odd \(h\) one may instead use the full matrix group of depth \((h+1)/2\) over \(E\) (its \(L\)-shift is at least \(h\)); the shell is then single with determinant and volume canceling. At even \(h\) the quotient of chain grades \(h,h+1\) consists of the two diagonal digits. The scalar quadratic logarithm on them produces two equal quadratic coefficients, as the leading endpoint is scalar over \(E\) and the lower inner coefficient has strictly smaller depth. The linear terms cancel, and the inner square trace is invisible since \(2h>r\). The normalized sum is \(\chi_{k_F}(-1)=\omega_{E/F}(-1)\), by squaring the normalized one-dimensional quadratic Gauss sum. Its normalization is \(q^{-1}\), since the initial volume has exponent \(2(m+2)-(2h+3)\) and the determinant exponent is \(-(2+2d)\). Thus the arithmetic factors give exactly the same sign. The spectral correction \(4+2d\) gives conductor \(8+2(m+h)\) as in Proposition~\ref{calcs:B2.13}. Both Euler factors are trivial.

Together with Proposition~\ref{calc:255ew}, Proposition~\ref{calc:255ex}, Lemma~\ref{calcs:B2.19}, Lemma~\ref{calcs:B2.21} this gives both directions, all scalar and rank-two signs and the determinant on the repeated row over the ramified base. On the unramified inner part of this row the two choices of the square root at \(\rho\) give the same induced classes as in Proposition~\ref{calcs:B2.10}.
\end{proof}

\begin{lemma}[Even outer level with ramified inner field]\label{calcs:B2.23}\label{calc:255fz}
For an unramified outer base, ramified inner field, and even outer level, the unramified correction of Proposition~\ref{calcs:B2.20} gives the same signed comparison for every matching perturbation below the inner depth. The conductor and Euler factors agree as well.
\end{lemma}
\begin{proof}
Keep \eqref{eq:calculation-43} and its notation, but \(m=2b\), still \(h<j\). We prove the same formula \eqref{eq:calculation-45}. We use the outer model and physical upper law from Proposition~\ref{calc:255fo} in \((1,M,Y,MY)\). Write \(V_\pm\) for the strictly upper or lower antilinear plane, \(P_\pm\) for its averaging projector in the common scalar Weyl model of Lemma~\ref{calc:255et}, and \(v\) for the unit vector of the physical upper law. For \(d>0\) this has diagonal lines \(D,D\) and is fixed by \(V_+\). At \(d=0\) its Lagrangian is transverse to \(V_-\) as proved in Proposition~\ref{calcs:B2.18}, now for the left Whittaker functional. In either case
\(\|P_- v\|=q^{-1},\qquad v_-=qP_-v\)
has the two diagonal lines \(D,D\) in the quotient \(V_-^\perp/V_-\). Indeed the first assertion follows by averaging the coefficient on \(V_-\) and using the zero intersection. At \(d=0\) a physical strictly upper digit with zero upper-right block reduces in the adapted basis by an \(F\)-linear block lower unipotent conjugation. It has the two indicated diagonal projections, with arbitrary upper one-dimensional entries in the two diagonal blocks. The correction \(T_Z\) adds only a lower component. Thus their images fix \(v_-\), proving the second assertion also in this boundary case.

\proofstep{1}{Upper support and the intertwining operator}\hypertarget{proofstep:650500}{}  For the upper average at \(Y^{-1}\) the same intersection argument as in Proposition~\ref{calcs:B2.20} works with \(N\) the antilinear grade-\(b\) group over grade \(b+1\). Here both \(N\) and \(Y^{-1} N Y\) lie in \(1+\frP_L^{m-1}\). Thus the full-support argument with the fixed first vector or last covector applies with \(j'=\min(j,m-1)\) in place of \(j\). This again forces the unit shell, and \(\lceil j'/2\rceil=n\) even for \(j=m\). In the linear basis \(Y^{-1} N Y\) can only add an antilinear lower-left digit at depth \(b-1\), and its linear part is at least depth \(b\), with diagonal and upper entries at least \(b+1\). For an upper intersection the physical lower block is zero. Conjugation into the linear basis has error of shift \(j'+2d+1\ge 2b\); hence this extra antilinear digit is zero. In detail, in \(N J_r^0(Y^{-1} N Y)\) the digit is multiplied on the left by the invertible lower diagonal entry of the linear unit. The left \(N\) introduces no digit at that depth. After its vanishing the remaining linear part of the last factor belongs to \(U_B^j\) since the lower-left depth \(b\) has shift \(2b+1\); the antilinear part belongs to \(N\). This proves equality of the upper intersections as before. The upper character on the common intersection gives the left upper functional there, so no extra volume or matrix factor occurs. We use the right vector \(v_-\) and left vector \(v\), normalizing by \((v,v_-)=q^{-1}\). The right lower detector \(n_-(T)\) with \(T=e_1 t\) acts trivially already for rows \(t\in(\pp^b)^2\). Indeed it is still purely lower at grade \(b\) in the linear basis, since the change is block lower unipotent on reduction. Its linear part belongs to \(U_B^j\), its antilinear component lies in \(V_-\) fixed pointwise by the correction of Lemma~\ref{calcs:B2.6}, and the logarithmic trace is zero since \(E_{12}T=0\). With \(R=c(0,1)\), \(RT=0\) gives
\begin{equation*}
\fitmath{.987\linewidth}{P_0(g')n_+(R)n_-(T)=
       \begin{pmatrix}I-TR&Tg'^{-1}\\0&I\end{pmatrix}P_0(g')n_+(R).}
\end{equation*}
The left upper phase is \(\phi_m(-tc)\), forcing the column to \((\pp^{b+1})^2\) of volume \(q^{-1}\); it now acts trivially by the ordinary character. The two cells have representatives \(k'=M_u^A(1+\pi^b X\sigma)\) modulo \(K_{b+1}\) with \(u\in U_E^n/U_E^{b+1}\), \(X\in k_E\), by the preceding cuts and the compact quotient convention of the unramified-inner calculation.

Write \(N_0=\overline{N_{L/E}Y/\pi}=\overline{B/\pi}\). The equality holds because the residue of \(M-A^\sigma\) is \(\kappa\), so its norm and the conjugate norm have the same leading digit \(\kappa^2\). In the basis \((1,Y)\) the matrix of multiplication by \(Y\) factors as
\begin{equation*}
\fitmath{.987\linewidth}{w\diag(1,\pi)\diag(1,N_{L/E}Y/\pi)
             \begin{pmatrix}1&\Tr_{L/E}Y\\0&1\end{pmatrix},
       \qquad w=\begin{pmatrix}0&-1\\1&0\end{pmatrix}.}
\end{equation*}
The final upper factor has trivial reduction. Thus the normalized kernel at \(Y\) is
\(K=W(w) qP_+P_- W(\diag(1,N_0)).\)
It is an isometry from the \(V_-\)-fixed space to itself and zero on its orthogonal complement, by the transverse projection relation. In particular \(\tr(KK^*)=q^2\). The operator-valued compact coefficient at \(Y^{-1}\) is \(\Xi(Y)^{-1}K^*\). For the detection in Proposition~\ref{calc:255es}, the outer coset count is \(q^4\) (two linear and two antilinear ground dimensions at the moving root), the inner one \(q^2\), and the compact model has dimension \(q^4\). Hence the multiplying scalar is determined by
\(q^4\tr(KK^*)\,c=q^4 q^2\Xi(Y)^{-1}\).
The kernel at the inverse is the adjoint by the same Cartan formula with interchanged coordinates.

\proofstep{2}{Evaluation of the middle Weyl operators}\hypertarget{proofstep:654247}{}  The toral diagonal comparison has ordinary error since \(n+d\ge b+1\) unless \(d=0\). The argument of Proposition~\ref{calcs:B2.20} then gives the common scalar summand 1. At \(d=0\), \(n=b\), and the whole variable lies in the middle subgroup. For every \(d\) the first-block middle digit belongs to the compact group: in the linear basis its linear upper-right component is zero on reduction, as the change on reduction is lower unipotent. Its representation is the quadratic logarithmic trace times the Weyl operator of its antilinear part, by the proof of the upper law (for \(d>0\), \(j\le 2b-1\) and the whole linear middle grade is allowed). The combined logarithmic traces cancel exactly by the upper-left identity \(G=M_A\). The toral digit at \(d=0\) has no diagonal antilinear component; any lower antilinear component fixes \(v_-\). In all cases the antilinear image of \(X\) is the first diagonal plane digit \(X\) up to a lower digit, allowing for \(T_Z\). This translation commutes with \(V_-\). The direct and dual matrix coefficients, after dividing by \((v,v_-)=q^{-1}\), consequently reduce to
\begin{equation*}
\fitmath{.987\linewidth}{(v_-,T_{\rm full}(X)v_-),\qquad
                        (Kv_-,T_{\rm full}(X)v_-).}
\end{equation*}
Indeed both right images lie in the lower fixed space, so one can project \(v\) onto that space. For the dual coefficient the upper intersection at \(Y^{-1}\) is precisely the one verified above. Any extra lower translation in \(T_{\rm full}(X)\) disappears on the invariant vectors. In particular the direct coefficient is 1 for \(X\in D\) and zero otherwise, with the same cut on the test.

On these lower invariants the diagonal matrix gives the second-plane rotation \(W_1(N_0)\) and the Levi multiplier \(\chi_E(N_0)\). The remaining turn exchanges diagonal planes with sign \(\chi_k(-1)\). The operator \(W(w)qP_+P_-\) on the off-diagonal fixed line has sign \(\chi_k(-1)\): if \(e_+\) is its upper fixed vector, use \(qP_-e_+\) as lower fixed vector and \(P_+P_-e_+=q^{-2}e_+\). The resulting coefficient is \(q(e_+,W(w)e_+)\) or its conjugate, equal to \(\chi_k(-1)\) by the same alternating pairing as above. Thus both turn signs cancel. With the opposite test plane the combined dual digit is exactly
\begin{equation*}
\fitmath{.987\linewidth}{\chi_E(N_0)
            |(W_1(N_0)v_D,T(X)v_D)|^2 ,}
\end{equation*}
where \(v_D\) is the unit vector of \(D\). Its squared-modulus sum is \(q\), equal to the direct count. The column volume \(q^{-1}\) cancels the determinant \(q\). The test compact label at \(B\) is \(-\chi_E(N_0)\eta(B)\) by Proposition~\ref{calc:308h}, leaving exactly \eqref{eq:calculation-45}.

Arithmetically the lower rank-two shell is unchanged. For the higher factor use the initial chain grade \(m+1\) over \(E\) at \(M-A^\sigma\) and residual grade \(m\). The lower inner label is ordinary there since \(j\le m\). The quotient of grade \(m=2b\) by \(m+1\) consists of the two diagonal digits, as the upper and lower entries have respective depths \(b+1,b\) already at both grades. Thus the remaining normalized scalar sum is
\begin{equation*}
\fitmath{.987\linewidth}{q_E^{-1}\sum_{x_1,x_2\in k_E}
                        \Psi_E(\kappa(x_1^2+x_2^2)/2)=1}
\end{equation*}
by \(\chi_{k_E}(-1)=1\). Indeed the determinant logarithm supplies both squares, and the inner trace is linear on this quotient. The initial self-dual volume is \(q_E^{2(m+1)-(2m+3)}=q_E^{-1}\), with unit endpoint. Thus the same arithmetic correction \eqref{eq:calculation-43}, conductors and Euler factors give the signed result in even level as well.
\end{proof}

\begin{lemma}[Remaining matching tests over an unramified base]\label{calcs:B2.24}\label{calc:255ga}
For an unramified outer base and ramified inner field, at either parity of the outer level, the corrected construction has matching individual quadratic factors for perturbations at or above the inner depth and below the outer level. This completes the matching comparisons over the unramified base.
\end{lemma}
\begin{proof}
Keep the definitions of Proposition~\ref{calc:255fw} and \eqref{eq:calculation-43} for both parities of \(m\). Take \(j\le h<m\). Now write
\begin{equation*}
\fitmath{.987\linewidth}{d=m-h\ge1,\quad l=h-j\ge0,\quad \Delta=m-j=d+l,\quad
      z=\pi^d,\quad Y=g_A(M)/z,\quad B=f(A)/z^2 .}
\end{equation*}
Here \(M-A\) has \(L\)-order \(2d\), so \(Y,B\) are units. Write \(y\) for the residue of \(Y\) in \(k_L=k_E\); then \(\bar B=y^2\) because the two conjugate higher norm endpoints have the same leading digit \(\kappa^2\). We prove \eqref{eq:calculation-39}, with positive sign in place of the initial minus of \eqref{eq:calculation-45}.

We use the physical basis \((1,M,Q,MQ)\), \(Q=g_s(M)/\pi^\Delta\) a uniformizer, also when \(l=0\). The changes \(P,P'=PU^{-1}\) from Proposition~\ref{calcs:B2.12} have exactly its upper-block form with second diagonal block \(\pi^l V\) or \(\pi^l V'\), where \(V-I,V'-I\) have depth at least \(d\). Indeed \(Y=\pi^l Q+t_0+t_1 M\) with integral \(t_i\). The test lattice is \(\OO_E+\pi^l\OO_L\) since \(M-s\) has matrix depth \(\Delta\), so it is preserved by \(Y,Y^{-1}\). The reductions of the upper blocks are \(M_y,-M_y\) as in Lemma~\ref{calc:255fk}. For \(l=0\) the physical reduction of multiplication by \(Y\) is now \(\left(\begin{smallmatrix}y&0\\1&y\end{smallmatrix}\right)\), and the test reduction is its companion matrix \(\left(\begin{smallmatrix}0&-y^2\\1&2y\end{smallmatrix}\right)\). Here the entries denote multiplication over \(k_E\).

\proofstep{1}{Cuts and toral phases}\hypertarget{proofstep:659850}{}  We use the ordinary projector and the cuts of Proposition~\ref{calcs:B2.12} at odd \(m\). At even \(m\) and \(l>0\) use both projectors and the boundary cancellation \eqref{eq:calculation-42}. For \(l=0\) the ordinary projector is the identity and no additional upper projection is needed: the column at depth \(b\) lies in the compact upper group and acts trivially, as the full \(K_b\) is allowed by \(j\le m-1\). The only changes to the support argument are as follows. After stripping physical upper rectangles, the fixed first vector or last covector absorbs the field unit into \(U_L^j\), by the ideal-chain argument above. The varying diagonal blocks of a block upper triangular increment of chain shift \(j\) have depth \(\lceil j/2\rceil\). Thus the initial toral bound is \(\lceil j/2\rceil\). Conversely a true diagonal at this depth in the basis \((1,Q)\) is in \(U_B^j\). For the boundary cancellation at even level the difference at depth \(b\) is in the compact group since \(2b-1\ge j\). Its middle linear digits act by their scalar logarithmic trace. These are the only inner-type facts used in those projection calculations. There is no inner middle digit left. Consequently the toral cut is
\begin{equation*}
\fitmath{.987\linewidth}{n_0=\max(\lceil j/2\rceil,p-d)
                       \le\lceil h/2\rceil,
   \qquad p=m+1-b .}
\end{equation*}
At \(l=0\), \(p-d\le\lceil j/2\rceil\) already.

Keep the upper shear in \(P\) or \(P'\) until it is removed by the left Whittaker law. The varying diagonal is compared with \(\diag_E(u,1)\) or \(\diag_E(1,u)\) in \((1,Q)\). The errors lie in ordinary depth \(n_0+d\ge p\). In \eqref{eq:calculation-40} one may omit the inverse true diagonal in their traces by the full first-commutator cancellation against \(s(D_0^{-1}-I)\), with errors of depth \(2n_0+2d>m\). Indeed the varying block and the physical basis changes together amount to conjugation by a matrix congruent to identity at depth \(d\), and \(M-s\) has depth \(\Delta\ge d\). In its dual-shear calculation there is a possible equality \(2n_0+\Delta=m\), but the diagonal blocks of \(M_{\rm phys}\) agree with multiplication by \(s\) modulo \(\pi^{\Delta+1}\). In the adapted basis both the leading matrix of \((M-s)/\pi^\Delta\) and the leading change of the basis after subtraction of identity and division by \(\pi^\Delta\) are strictly lower in blocks, since \((M-s)/\pi^\Delta\) is a uniformizer and \(Q\) is one too. Their first-order diagonal contributions vanish. This supplies the extra digit in the dual-shear estimate. Hence the two toral summands are exactly
\begin{equation*}
\fitmath{.987\linewidth}{\zeta(u)\psi_E(-C_\zeta(u-1)),\qquad
      \zeta(u)\psi_E(-C_\zeta(1-u^{-1})).}
\end{equation*}
They give equal nonzero sums by Proposition~\ref{calcs:B2.12}, including \(h=j\). This use of the physical basis avoids assuming an arbitrary diagonal in \((1,Y)\) lies in the inner chain group.

\proofstep{2}{Residual average at the middle digit}\hypertarget{proofstep:662849}{}  At odd outer level there is none. At even level and \(l>0\), \(Y\) has scalar physical reduction \(yI\) and the exact finite average of Lemma~\ref{calcs:B2.17} applies. The only compact facts needed there are the scalar leading coefficient \(\bar s I\), the diagonal-plane lines \(D\), the upper off-diagonal fixed vector, and the scalar inner action by the field label, all verified here. This gives quotient 1.

At even level and \(l=0\), keep both off-diagonal planes. Write the test variables in the direct and dual cells as
\(k'=M_u^A(1+\pi^b X\sigma),\qquad -M_B^{-1} k'\)
respectively, modulo the ordinary subgroup. First remove the left upper rectangles for the toral arguments just computed, before acting on the common right digit. For the toral variable alone \(M_u^A\) commutes with \(M_B\), so the preceding dual-shear computation applies without alteration. The remaining direct compact operator has trivial outer reduction since \(u\equiv1\bmod\pi\). In the dual the corresponding operator has outer action \(W(Y_{\rm phys})^{-1}\), because only the field endpoint has nonidentity reduction after stripping the upper factors. The test-to-physical change reduces to a linear upper unipotent, fixing the outer vector. Conjugate both operators and the right grade-\(b\) digit to the test chart: the endpoint is now the companion matrix displayed above, and the right antilinear digit is exactly \(X\) in the first diagonal plane since \(P_0(-M_B^{-1}k')=U M_Y^{-1}\diag(k',I)\). Its logarithmic trace cancels the test trace. This is precisely the finite contraction proved for \(h\le r\) in Lemma~\ref{calc:255fj}. That computation uses the factorization of the companion matrix and the norm parameter, without requiring distinct roots. It gives \(\chi_E(y^2)=1\) after the column volume, as required.

\proofstep{3}{Arithmetic comparison by rank-two standard factors}\hypertarget{proofstep:664714}{}  Again use the two rank-two standard factors over \(E\). Their endpoints are \(M-A, M-A^\sigma\), with heights \(h,m\) and determinant valuations \(2d,0\); the correction \eqref{eq:calculation-43} is trivial at both. For either height \(t\in\{h,m\}\) the inner ramified coefficient is ordinary on \(U_B^t\), since \(t\ge j\). At odd \(t\) use the ordinary subgroup \(K_{(t+1)/2}(E)\); the endpoint divided by \(\pi^{m-t}\) is an invertible integral matrix. At even \(t\) use chain grades \(t+1,t\) as in Lemma~\ref{calc:255fz}. The normalized quadratic sum on the two diagonal digits is again 1, also when \(t=j\), since the normalized inner coefficient then contributes a strictly lower matrix on reduction and its trace is linear on the residual group. In every case the remaining field action is the compact label at the endpoint, multiplied by the corresponding test norm character. Their product is \eqref{eq:calculation-39}. The conductor is \(8+4(m+h)\) with trivial Euler factors. This completes the matching comparisons on the unramified base.
\end{proof}

\begin{proposition}[Exhaustion in odd residue characteristic]\label{calcs:B2.25}\label{calc:255gb}
In odd residue characteristic, the corrected constructions on the two repeated quadratic strata are bijective and preserve determinants and all individual scalar and quadratic factors. Together with the regular quartic, odd-Swan, and depth-zero cases, they exhaust the supercuspidal inputs and extend to their scalar orbits.
\end{proposition}
\begin{proof}
For the two repeated strata of Proposition~\ref{calc:308k} use
the positive Cartan transfers Propositions~\ref{calcs:B2.7}--\ref{calcs:B2.8}, followed by
\eqref{eq:calculation-48}--\eqref{eq:calculation-49}. The same formula \eqref{eq:calculation-51} treats all four matching cases at \(t>0\);
for \(t=0\) see \S\ref{loc:rep-7}. In that notation we record
the precision and sign checks for the individual calculations.

For the ordinary cut at odd \(m\), over the ramified base the four entry bounds on the rectangle of shift \(b+i\) are \(\lceil(b+i)/2\rceil,\lfloor(b+i)/2\rfloor+1,\lfloor(b+i)/2\rfloor,\lceil(b+i)/2\rceil\) in matrix order. Pairing its first column against the last row, or its last row against the inverse first column, gives exactly grade \(b-\lfloor D\rfloor\) on the torus. This bound is redundant for \(h<j,\ L/E\) ramified. In all the higher perturbation calculations the first commutator in the trace against \(s(D_0^{-1}-1)\) vanishes because the true diagonal commutes with \(s\). For a ramified inner field at the possible equality \(2\lceil j/2\rceil=j\), the missing digit in the diagonal blocks follows from odd \(L\)-shift: an endomorphism of shift \(2a+1\) in a valuation basis \(1,Q_0\), \(v_L Q_0=1\) in normalized \(L\)-units, has diagonal blocks of \(E\)-shift at least \(a+1\). We apply this also to the first change of basis. This accounts for the boundary in Proposition~\ref{calc:255fy}, Lemma~\ref{calc:255ga}. For the projected even outer calculation one must impose the second cut \(b+1-d\) by \eqref{eq:calculation-42} before dropping the inverse diagonal. The commutator there gives \(-\omega(\rho x,a)/2\) since the upper and lower antilinear entries are \(-y(x-\rho^{-1}a),-a/y\). Consequently the two averages really are Weyl orthogonality with the indicated ordering. At \(l=0\) use the companion turn, valid for a repeated root too. The opposite test plane cancels the absolute value of the diagonal-plane coefficient after summation, and the two turn signs \(\chi_k(-1)\) cancel each other. The residual quadratic character of \(B\) divided by its uniformizer power cancels the test unit correction. For nonintegral \(t\) with unramified base the compact test still contributes \((-1)^{v_E B}=-1\). For integral positive \(t\) the remaining compact ratio is \(1\) for odd \(t\), and \(\chi_{k_E}(-1)\) for even \(t\): the two opposite quadratic sums when \(h>R\), or the one-plane pairing \(\langle\Ad_y e_0,f_0\rangle=-1\) of Proposition~\ref{calcs:B2.14} when \(t=R\) is even. These computations use the compact action, including the left field operator at a regular endpoint.

For the arithmetic calculation always induce from \(E\) first. The fourth power of the induction constant is 1. With \(B_1=N_{L/E}(M-A),\ B_2=N_{L/E}(M-A^\sigma)\), the endpoint products are \(zY\) and \(B_1B_2^\sigma=z^2B\). The two tame corrections for a ramified base cancel on these products by \(v_E B_2=2\), hence \(B_2^\sigma/B_2\) is principal. For an unramified base the correction in \eqref{eq:calculation-43} contributes exactly \((-1)^{2t}\) since \(v_E B_1=2D\). With these removed, for \(L/E\) ramified use the rank-two ordinary shells at odd integral heights and at \(R=j-1/2\), and the two diagonal digits at even integral heights as in Proposition~\ref{calcs:B2.22}, Lemma~\ref{calcs:B2.23}. The latter give \(\chi_{k_E}(-1)\) each time. For \(L/E\) unramified the inner unramified sign on the product is \((-1)^{m-t}\); each even height contributes \(-\chi_{k_E}(-1)\) by the quadratic trace form, with the extra quadratic character of the normalized low coefficient precisely canceled by the inner residue rectifier when \(R=t>0\) is even. At \(t>R\) the normalized low coefficient belongs to \(k_E^\times\) on reduction. The signs therefore give the same answer since even \(m\) requires \(e=1\).

The correction is independent of the inner field. For an unramified
inner extension the unramified quadratic character is a self-twist
by the norm, as in Proposition~\ref{calc:255ex}.

\proofstep{1}{Exhaustion of matching quadratic tests}\hypertarget{proofstep:670329}{}  In the repeated rows the two oriented top characters are distinct. A matching irreducible rank-two test has the inverse of one of these characters. Its two-dimensional orbit is then exactly the conjugate pair, so it is induced from the same base by Proposition~\ref{calcs:B1.11}. After orientation its lower perturbation has height \(h<m\). Over the base, removing the leading scalar leaves an irreducible rank-two representation of depth \(<m\). Choose a scalar-minimal representative, absorbing the lower scalar into the outer character. Local rank two in odd residue characteristic gives the unramified inner field at integral minimum depth (including the regular tame type at zero), and the ramified inner field with odd level \(r=2j-1\) at half-integral minimum depth. In the latter case \(h<j\) and \(j\le h<m\) exhaust the possibilities. If the base and inner field are both unramified,
Proposition~\ref{calc:255fo} gives the nonmatching comparisons.
For matching tests, use Proposition~\ref{calcs:B2.10} at odd outer
level and Lemmas~\ref{calcs:B2.16} and~\ref{calcs:B2.17}
at even outer level.

If the base is unramified and the inner field is ramified,
Proposition~\ref{calcs:B2.18} treats the nonmatching tests.
For matching tests with \(h<j\), apply
Proposition~\ref{calcs:B2.20} and Lemma~\ref{calcs:B2.23};
for \(j\le h<m\), apply Lemma~\ref{calcs:B2.24}.

If the base is ramified and the inner field is unramified,
Proposition~\ref{calcs:B2.10} treats both nonmatching and matching
tests, using Propositions~\ref{calcs:B2.13} and~\ref{calcs:B2.15}
for the latter.

If both fields are ramified, Lemma~\ref{calc:255fu} treats the
nonmatching tests. The matching tests are covered by
Lemma~\ref{calcs:B2.21} for \(h<j\) and
Proposition~\ref{calcs:B2.22} for \(j\le h<m\).

The signed comparison of determinants and individual scalar factors is Proposition~\ref{calcs:B2.9}, with invariance under the final choices verified in Lemma~\ref{calcs:B2.19}, Proposition~\ref{calcs:B2.20}. These also keep the nonmatching comparisons.
The inverse at the oriented root, including a nilpotent part
in the leading matrix, is proved in \S\ref{loc:rep-11}.

For the complete odd-residue division use \eqref{calc:308a}, Proposition~\ref{calc:308b}, Proposition~\ref{calc:308d}, Propositions~\ref{calc:308f}--\ref{calc:308h} for depth zero and the degree-four unramified leading orbit, Proposition~\ref{calc:308i} for odd minimum Swan, and Proposition~\ref{calc:308j} for nonscalar normalized square at half-integral depth. By Proposition~\ref{calcs:B1.11} the only remaining positive-depth possibilities are the two repeated strata just treated. The reduction also applies in residue characteristic three, since four is invertible. The passage to nonsupercuspidal quartic representations is made
in \S\ref{sec:assembly} after the constituent comparisons.
\end{proof}

\begin{lemma}[Inversion on the repeated quadratic strata]\label{calcs:B2.26}\label{calc:255oo}
In odd residue characteristic, the last nontrivial ramification quotient of a positive-depth scalar-minimal quartic parameter has a character orbit of size two or four. In the size-two case, its stabilizer identifies the quadratic base and recovers the inner representation used by the repeated-stratum inverse. The unramified correction changes precisely the lower matching sign required when the inner field is ramified.
\end{lemma}
\begin{proof}
We justify the orbit division and identify the constituents
used in the inverse of \S\ref{loc:rep-11}.

Let the residue characteristic be odd. On the Weil side use the last nontrivial upper ramification quotient at positive scalar-minimal depth \(D=m/e\), in lowest terms. Its character spaces form one orbit of size \(d\mid4\), each of dimension \(4/d\), since a proper suborbit would give an invariant subspace. The stabilizer contains wild inertia. The determinant on one character space raised to any inverse of \(4/d\) modulo the residue characteristic extends its top character to the stabilizer. This works also in residue characteristic three. For \(d=1\) the inverse character would lower the break by a scalar twist. Thus \(d=2,4\). On passing to a tame splitting field of ramification index \(a\) as in Proposition~\ref{calcs:B1.11}, the frequency of the character has grade \(-aD\), and multiplying a uniformizer by an \(a\)-th root of unity acts through all the \(e\)-th roots on its residue coefficient. This proves that the inertia orbit has size \(e\); the remaining orbit is Frobenius on the \(e\)-th power of that coefficient. For the repeated case \(d=2\) this forces exactly the unramified base at integral depth and a ramified quadratic base at half-integral depth. In the latter case, for residue square digit \(u\), the field is \(F(\sqrt{\pi\widetilde u})\); replacing the unit lift does not change it by Hensel, and using \(u^{-1}\) gives the same square class. The graded primary alternatives on the compact side of Proposition~\ref{calcs:B1.11} agree: an invertible homogeneous shift permutes the residue layers transitively, so each has dimension \(4/e\) and the degree of its single irreducible primary factor divides \(4/e\). Degree one at integral depth is excluded by scalar minimality. This argument counts the primary factors and does not require diagonalizability within a repeated block.

Fix one of the two top characters \(\vartheta\), with stabilizer \(W_E\). For a two-dimensional irreducible \(S\) with scalar top \(\vartheta\), restriction of \(\Ind_{W_E}^{W_F} S\) gives \(S\oplus S^\sigma\) by the two cosets. Their distinct top characters pick out the two summands intrinsically. A nonzero invariant subspace contains one of them by projection to its character spaces, hence both by conjugacy. Conversely the \(\vartheta\)-space of a given irreducible quartic is irreducible under \(W_E\), since a proper nonzero submodule together with its conjugate would be a proper subrepresentation. Induction of this space recovers the original quartic.

The two corrections in \eqref{eq:calculation-48}
are tame, so preserve these top spaces. In the ramified case the
opposite oriented top fixes \eqref{eq:calculation-49} by the ordinary shell there.
For the unramified correction one can also read off the sign
from the conductor. The scalar \(\sqrt{-1}^{\,v_F}\) restricts by the norm to \((-1)^{v_E}\). Each scalar test of depth \(t_i\) has conductor
\(4(1+\max(m,t_i))\), a multiple of four since \(m,t_i\)
are integral. The same divisibility holds for a sum of two
such conductors, for the nonmatching supercuspidal exponent
\(8(1+\max(m,t))\) since \(2t\) is integral, and for the
matching exponent \(8+4(m+h)\) above the ramified inner depth. The lower matching exponent \(8+4m+2r\) for odd \(r\) is \(2\bmod4\). The unramified twist therefore changes precisely the necessary sign there. Its additive-character scaling power is also divisible by four.
\end{proof}

\section{Signed comparisons for the repeated quadratic data}\label{loc:signed-quadratic}\runningguide{Part \thepart\quad\S\thesection\qquad Signed comparisons for the repeated quadratic data}

\begin{lemma}[Correction and induction for matching quadratic tests]
For a ramified oriented base \(E/F\), the tame character
\(\xi=\alpha_E^{-1}\) in \eqref{eq:short-odd-ind} is uniquely
determined by its restriction to \(F^\times\) and its value
on the opposite coefficient. For an unramified base take
\(\alpha_E=(-1)^{v_E}\). These rules are independent of the
uniformizer and the lower coefficients, and transport
with the orientation. For a matching quadratic test, the
arithmetic pair factor is the product of the two indicated
standard factors over the oriented quadratic field.
\end{lemma}

\begin{proof}
We now compute on the quadratic endpoints of
\S\ref{app:B2}. Throughout, \(\rec_{2,E}\) denotes
the local quadratic construction over \(E\).
Let \(E/F\) be the oriented quadratic base and \(\pi_2\) the actual inner representation recovered by the positive Cartan normalization of Propositions~\ref{calcs:B2.7}--\ref{calcs:B2.8}. Set

\begin{equation}\label{eq:calculation-48}
\fitmath{.862\linewidth}{V(\Pi)=\Ind_{W_E}^{W_F}\rec_{2,E}
 (\pi_2\otimes(\alpha_E\circ\det_E)),\qquad
 \alpha_E=\begin{cases}(-1)^{v_E},&E/F\text{ unramified},\\
 \xi^{-1},&E/F\text{ ramified}.
 \end{cases}}
\end{equation}

Only the local rank-two construction, twists, determinants and standard factors are needed here. For the ramified base \(m\) is odd. Let \(a_-\) be the opposite oriented coefficient, write \(a_-=\rho^{-m}u_-\) for a trace-zero uniformizer, put \(s=\omega_{E/F}(-1)\), and let \(\chi_2\) denote the residue quadratic character. Define

\begin{equation}\label{eq:calculation-49}
\fitmath{.862\linewidth}{\xi|_{U_E^1}=1,\qquad \xi|_{\OO_E^\times}=\chi_2,
 \qquad
 \xi(\rho)=s^{(1-m)/2}\chi_2(\bar u_-)/\lambda_{E/F}(\psi_F).}
\end{equation}

Since \(\lambda^2=s\), this is the unique solution of \(x^2=s\) and \(x^{-m}\chi_2(\bar u_-)=\lambda\). The local rank-two ordinary shell at \(a_-\) selects it: the compact shell is \(\theta(a_-)^{-1}\psi_E(a_-)\), while the induced Tate shell has extra factor \(\lambda\xi(a_-)^{-1}\). Replacing \(\rho\) by \(v\rho\) for a ground unit \(v\) multiplies the prescribed value by \(\chi_2(\bar v)^m=\chi_2(\bar v)\), as required. Lower terms in the coefficient do not change \eqref{eq:calculation-49}, and conjugating the orientation transports the character. Indeed \(\rho^2=-N_{E/F}\rho\) is a ground uniformizer,
so \(\xi(\rho^2)=s=\omega_{E/F}(\rho^2)\), and the characters
also agree on ground units. An arbitrary unit multiplier of
\(\rho\) differs from a ground unit by a principal unit.

For the unramified base, \((-1)^{v_E}\) is trivial after norm
pullback from an unramified quadratic inner field and thus
gives a self-twist there. For a ramified inner field the
adjacent-lattice calculation of
Proposition~\ref{calcs:B2.20} and Lemma~\ref{calcs:B2.23}
distinguishes the two unramified signs. The opposite
coefficient alone cannot distinguish them at even \(m\).

For a matching quadratic test, local Weil induction and Mackey give

\begin{equation}\label{eq:calculation-50}
\fitmath{.862\linewidth}{\varepsilon_F(V\otimes\Ind_{E/F}\eta,\psi_F)
 =\lambda_{E/F}(\psi_F)^4
 \varepsilon_E(S\eta,\psi_E)\varepsilon_E(S\eta^\sigma,\psi_E),
 \quad S=\rec_{2,E}(\pi_2\alpha_E).}
\end{equation}

The fourth power is one. Thus every matching arithmetic calculation below is a product of two rank-two standard factors. Ordinary induction of Weil representations in \eqref{eq:calculation-50} entails no automorphic induction theorem.
\end{proof}

\subsection{Common matching formula}\label{loc:rep-2}

\begin{proposition}[The common signed matching factor]
For a matching quadratic test of positive inner depth in
the repeated quadratic construction, the compact and
arithmetic factors have the common value
\eqref{eq:short-match}. In that formula the sign is
\((-1)^{2t}\) for an unramified outer field,
\(\omega_{E/F}(-1)\) for a ramified outer field with
positive even integral \(t\), and one otherwise.
The common conductor is \(8+4(m+t)/e\), and the
Euler factors are one. The inner-depth-zero case is
the finite cuspidal sum of \S\ref{loc:rep-7}.
\end{proposition}

\begin{proof}
Choose a scalar-minimal inner representation over \(E\), with quadratic inner field \(L/E\). Its depth is \(R=r\) for an unramified inner field and \(R=j-\tfrac12\) for a ramified inner field of odd level \(2j-1\). Always \(R<m\). A matching test has lower perturbation \(\zeta\) of integral height \(h<m\), with zero used for a tame or unramified character. Put

\begin{equation*}
\fitmath{.982\linewidth}{e=e(E/F),\quad w=e-1,\quad k_0=(m+w)/e,
 \quad t=\max(R,h),\quad D=m-t,}
\end{equation*}
\begin{equation*}
\fitmath{.982\linewidth}{z=\pi^{\lfloor(D+2w)/e\rfloor},\quad
 \gamma=D+2w-e v_Fz,\quad i=\lfloor\gamma\rfloor,
 \quad\phi=\psi_F(\pi^{-k_0}\cdot).}
\end{equation*}

We use the following scaled coefficients and polynomial notation

\begin{equation*}
\fitmath{.982\linewidth}{M=\pi^{k_0}(a+\beta),\quad A=\pi^{k_0}(a-C_\zeta),
 \quad g_A(Z)=N_{E/F}(Z-A),\quad f(Z)=N_{L/F}(Z-M),
 \quad Y=g_A(M)/z,\quad B=f(A)/z^2.}
\end{equation*}

Write \(\Xi=\Xi_r(\mu\circ N_{L/E})\) for the full compact field
label, where \(\Xi_r\) belongs to the scalar-minimal inner
representation. Write \(\Lambda=\mu^{-1}\zeta\) for the test
representation's inducing Weil character if \(e=1\), its
compact character if \(e=2\). In the latter case the inducing
character in \eqref{eq:calculation-50} is \(\Lambda\xi\).
For \(t>0\) the answer is

\begin{equation}\label{eq:calculation-51}
\fitmath{.862\linewidth}{{\;
 \Xi(zY)^{-1}\Lambda(z^2B)^{-1}
 \phi(2\Tr_{L/F}M-4\Tr_{E/F}A)
 \begin{cases}
 (-1)^{2t},& e=1,\\
 \omega_{E/F}(-1),&e=2,\ t\text{ positive even integral},\\
 1,&e=2,\ t\text{ not even integral}.
 \end{cases}\; }}
\end{equation}

The conductor is \(8+4(m+t)/e\). Both Euler factors are one. The finite inner endpoint \(t=0\) is treated in \S\ref{loc:rep-7} below.

The shell evaluations in \S\S\ref{loc:rep-3}--\ref{loc:rep-8}
give the signs, volumes, depth-zero endpoint, and conductor
asserted here.

\end{proof}

\subsection{Ramified inner field and the adjacent-lattice sign}\label{loc:rep-3}

\begin{lemma}[The adjacent-lattice sign for a ramified inner field]
Suppose the inner field is ramified and the matching
perturbation has depth below the inner threshold.
After the indicated endpoint characters and additive
phase are removed, the compact pair factor has sign
\(-1\) over an unramified outer quadratic field and
sign \(1\) over a ramified outer quadratic field.
These are exactly the signs selected by the corrections
in \eqref{eq:short-odd-ind}.
\end{lemma}

\begin{proof}
Let \(E/F\) be unramified, \(L/E\) ramified,
\(R=j-\tfrac12\) and \(h<j\). We first take \(m=2b-1\).
The even outer level uses the middle space of
\S\ref{loc:rep-5}. Set \(d=m-j\), \(z=\pi^d\). The valuations are

\begin{equation*}
\fitmath{.982\linewidth}{v_L(M-A)=2d+1,\quad v_L(M-A^\sigma)=0,
 \quad v_LY=1,\quad v_EB=1.}
\end{equation*}

Multiplication by \(Y\) has inner elementary divisors \((0,1)\). The inner and outer coset counts are \(q^2,q^4\), and the positive Cartan kernel is \(q^{-1}\). Use the coefficient pairing of Proposition~\ref{calc:255es}
in its indexed form in Proposition~\ref{calc:255eu}.
The inner field vector transforms under \(Y\) by \(\Xi(Y)\),
so the coset at \(Y^{-1}\) is admissible. Pairing the
corresponding unit vectors against the inverse coset kernels
gives, for the outer coefficient \(c_4\) at \(Y^{-1}\),
\[
 q^4 q^{-1} c_4=q^2\Xi(Y)^{-1}.
\]
Here the normalizer values are one at odd \(m\), and both
coefficient pairings are normalized at the identity. Hence
\(c_4=q^{-1}\Xi(Y)^{-1}\).

This coefficient survives upper averaging. The translated support is \(NJ_r^0(Y^{-1}NY)\); the last factor can add only a lower-left block digit of depth \(b-1\). After the fixed first vector absorbs the field multiplier into \(U_L^j\), the physical-to-linear basis error has chain shift at least \(j+2d+1\ge2b\). Thus the antilinear part of the new digit is zero. Its linear part is already in \(U_B^j\), because its chain shift is \(2b-1\ge j\). The upper intersections and their characters are the same before and after translation. There is no additional volume.

The direct fixed last covector and dual fixed first vector give the common cells \(M_u^A\), \(u\in U_E^{n}/U_E^b\), \(n=\lceil j/2\rceil\). We use the exact polynomial identity

\begin{equation}\label{eq:calculation-52}
\fitmath{.862\linewidth}{P_0(-M_B^{-1}k)=U M_Y^{-1}\diag(k,I).}
\end{equation}

The field operator stays on the left of the varying digit. Comparison with a true \(E\)-linear diagonal costs depth \(n+d\ge b\). The first commutator against the scalar coefficient has zero trace; further errors have depth \(2n+2d\ge m+1\). If \(d=0\), \(2n>m\) suffices. The toral summands are both \(\zeta(u)\psi_E(-C_\zeta(u-1))=1\), because \(2n\ge j>h\). The determinant \(q\) cancels the coefficient \(q^{-1}\). The test representation's actual compact value on \(B\) is \(-\Lambda(B)\), since its level is odd and \(v_EB=1\). JPSS cancels the central minus in \eqref{eq:calculation-52}. This proves the minus in \eqref{eq:calculation-51}.

In \eqref{eq:calculation-50}, before the correction, the two standard shells have determinant valuations \(2d+1,0\), and give \eqref{eq:calculation-51} without the minus. Twisting the inner representation by \((-1)^{v_E}\) changes precisely the lower shell. Thus the correction in \eqref{eq:calculation-48} is forced by this native integral.

For \(E/F\) ramified, put \(m=2b-1\), \(\Delta=m-j\), \(\varepsilon=\Delta\bmod2\), \(z=\pi^{1+\lfloor\Delta/2\rfloor}\). The two endpoint \(L\)-orders are \(3+2\Delta,2\), so \(v_LY=2\varepsilon+1\). The inner elementary divisors are \((\varepsilon,\varepsilon+1)\); coset counts \(q,q^2\) give coefficient \(q^{-1/2}\Xi(Y)^{-1}\). The detector volume \(q^{-\varepsilon}\) and determinant \(q^{\varepsilon+1/2}\) cancel it. The upper-intersection proof is the same in period-two grades, and the common cut is again \(\lceil j/2\rceil\).

With \(B_1=N_{L/E}(M-A)\), \(B_2=N_{L/E}(M-A^\sigma)\), the arithmetic correction is

\begin{equation*}
\fitmath{.862\linewidth}{\alpha_E(B_1B_2)\xi(B_1B_2^\sigma)
 =\xi(B_2^\sigma/B_2)=1,}
\end{equation*}

because \(v_EB_2=2\), so its conjugate quotient is principal. The other possible square-root choice changes the lower shell by minus one. This proves both the positive native sign and the opposite-oriented inverse correction in \eqref{eq:calculation-48}.
\end{proof}

\subsection{The threshold and higher perturbations}\label{loc:rep-4}

\begin{lemma}[Matching signs at the inner threshold]
For a ramified inner field, at and above the inner
threshold the two ordinary residual sums have ratio
one at odd perturbation depth and
\(\chi_{k_E}(-1)\) at even perturbation depth.
Thus the remaining sign is one over an unramified
outer field and \(\omega_{E/F}(-1)\) over a ramified
outer field at the even threshold. The boundary case
is included, and the arithmetic standard factors
give the same signs.
\end{lemma}

\begin{proof}
Keep the physical uniformizer \(Q\) to define the inner chain when \(h\ge j\); \(Y\) is no longer a uniformizer. Put \(d=m-h\), \(l=h-j\). The test order is \(\OO_E+\rho^l\OO_L\), and \(Y\) is a unit up to its prescribed scalar chain translation. After stripping the upper shear the common toral cutoff is

\begin{equation*}
\fitmath{.982\linewidth}{n_0=\max(\lceil j/2\rceil,p-d)\le\lceil h/2\rceil,
 \quad p=m+1-b\ (e=1),\quad p=b\ (e=2).}
\end{equation*}

The two summands are

\begin{equation}\label{eq:calculation-54}
\fitmath{.862\linewidth}{\zeta(u)\psi_E(-C_\zeta(u-1)),\qquad
 \zeta(u)\psi_E(-C_\zeta(1-u^{-1})).}
\end{equation}

The delicate equality is \(2\lceil j/2\rceil=j\). In a valuation basis \(1,Q\), an endomorphism of odd \(L\)-shift \(2a+1\) has diagonal entries of \(E\)-depth at least \(a+1\). We apply this to both the coefficient and the first basis change. It supplies the missing digit in the dual-shear trace at \(h=j\). The first commutator against the scalar coefficient is zero by cyclicity, and all remaining terms are beyond the additive conductor. Thus \eqref{eq:calculation-54} holds at the endpoint, not only above it.

Under \(u\mapsto u(1+y)\), \(y\in\pp_E^{\lfloor h/2\rfloor+1}\),
the multipliers in \eqref{eq:calculation-54} are
\(\psi_E(C_\zeta(1-u)y)\) and \(\psi_E(C_\zeta(1-u^{-1})y)\).
Since \(v_E(C_\zeta)=-h\), orthogonality cuts both sums to
\(U_E^{\lceil h/2\rceil}\). At odd \(h\) both remaining
functions are constant. At \(h=2a>0\), put \(u=1+x\) with
\(v_E x\ge a\). The quadratic-logarithm convention gives
\(\zeta(1+x)=\psi_E(C_\zeta(x-x^2/2))\), and the two
summands are \(\psi_E(\mp C_\zeta x^2/2)\). This uses
\(3a\ge h+1\) and holds also in residue characteristic three.
Their nonzero Gauss sums have ratio \(\chi_{k_E}(-1)\): one for the unramified base, \(\omega_{E/F}(-1)\) for the ramified base. The arithmetic low standard shell in \eqref{eq:calculation-50} has the same two residual diagonal quadratic digits, whose normalized product is \(\chi_{k_E}(-1)\). At \(h=j\) the lower inner coefficient has strictly lower reduction and adds only a linear trace; it changes no quadratic coefficient. This establishes all higher matching signs and the exact transition.
\end{proof}

\subsection{Even outer level and finite contractions}\label{loc:rep-5}

\begin{lemma}[Finite contractions at even outer level]
At even outer level, the companion endpoint and the
projected scalar endpoint introduce no additional
sign into the matching formula. The adjacent-lattice
contraction retains the same minus sign as at odd
outer level. These assertions include a repeated-root
companion and the Jordan boundary.
\end{lemma}

\begin{proof}
Let \(k_E/k\) be quadratic, \(|k|=q\), and \(T\) the Weyl representation on the plane \(k_E\), with dimension \(q\) and law \(T(x)T(y)=\Psi(\omega(x,y)/2)T(x+y)\). For a unit vector \(v\),

\begin{equation}\label{eq:calculation-55}
\fitmath{.862\linewidth}{\sum_{x\in k_E}T(x)|v\rangle\langle v|T(x)^{-1}=qI.}
\end{equation}

This follows because the left side commutes with every Weyl operator and has trace \(q^2\).

\proofstep{1}{Companion endpoint}\hypertarget{proofstep:689997}{} 

For any invertible companion matrix, including one with a repeated root,

\begin{equation*}
\fitmath{.982\linewidth}{y=\begin{pmatrix}0&-n\\1&\Tr y\end{pmatrix}
 =w\diag(1,n)
   \begin{pmatrix}1&\Tr y\\0&1\end{pmatrix}.}
\end{equation*}

The turn exchanges the diagonal planes with sign \(\chi_k(-1)\), while its coefficient between the upper and lower off-diagonal fixed lines is \(q^{-1}\chi_k(-1)\). These two signs cancel. Let \(W_1(U)\) implement multiplication by \(U/U^\sigma\) on a diagonal plane. Including the opposite test plane, the direct and dual middle sums are

\begin{equation*}
\fitmath{.982\linewidth}{\chi_{k_E}(U)\sum_X|(v,W_1(U)T(X)v)|^2,}
\end{equation*}
\begin{equation*}
\fitmath{.982\linewidth}{q^{-1}\chi_{k_E}(nU)\sum_X|(W_1(n)v,W_1(U)T(X)v)|^2.}
\end{equation*}

Both sums are \(q\) by \eqref{eq:calculation-55}, and the dual detector volume is \(q\). The displayed characters are exactly the test representation's compact-to-Weil correction. They cancel for each residue unit \(U\), including inner level zero. This proves the outer contraction in Lemma~\ref{calc:255fj} and the \(l=0\) boundary of Lemma~\ref{calc:255ga}.

\proofstep{2}{Projected scalar endpoint}\hypertarget{proofstep:691213}{} 

For \(l>0\), put \(\rho=y/y^\sigma\), \(W=W_1(y)\). The upper rectangle projection must be retained until it gives the extra cut \(b+1-d\). Its boundary transformation under \(\delta=\pi^bM_w^A\) is

\begin{equation*}
\fitmath{.982\linewidth}{\phi_m\big(z\tr(H T'(k^{-1}-I)\delta)\big).}
\end{equation*}

Since \(\bar T'=-M_y\) is invertible, averaging \(w\) kills the boundary \(v_E(u-1)=b-d\). The upper/lower factorization then has antilinear upper and lower entries \(-y(x-\rho^{-1}a)\), \(-a/y\), and consequently commutator phase \(-\omega(\rho x,a)/2\). Its full residual quotient is

\begin{equation*}
\fitmath{.862\linewidth}{q^{-2}\sum_{a,x}\Psi(-\omega(\rho x,a)/2)
 (v,T(a)W^{-1}v)(v,T(x-\rho^{-1}a)W^{-1}v)
 \overline{(v,T(x)W^{-2}v)}=1.}
\end{equation*}

Indeed, by the Weyl law the phase times the second operator is \(T(x)W^{-1}T(-a)\). The \(x\)-sum in \eqref{eq:calculation-55} gives \(q\overline{(v,T(a)W^{-1}v)}\); a second application gives another \(q\). No assumption on the order of \(\rho\) is used. This proves Lemma~\ref{calc:255fk} and the \(l>0\) part of Lemma~\ref{calc:255ga}.

\proofstep{3}{Even adjacent lattice}\hypertarget{proofstep:692376}{} Work on the even adjacent lattice. 

For a ramified inner field below \(j\), let \(P_\pm\) average the upper and lower off-diagonal planes. The physical upper-law vector satisfies \(\|P_-v\|=q^{-1}\), also at \(\Delta=0\), since its Lagrangian meets the lower plane trivially. Its projected diagonal-plane image is \(D\oplus D\). Put \(v_-=qP_-v\). The normalized arrow is

\begin{equation*}
\fitmath{.982\linewidth}{K=W(w)qP_+P_-W(\diag(1,N_0)),
 \quad N_0=\overline{N_{L/E}(Y)/\pi}=\overline{B/\pi}.}
\end{equation*}

It is an isometry on the lower-plane invariant space of dimension \(q^2\). The translated upper-intersection calculation eliminates the possible new antilinear lower-left digit of depth \(b-1\). The detector has volume \(q^{-1}\) and determinant \(q\). The turn signs cancel as above; the residual sum is

\begin{equation*}
\fitmath{.982\linewidth}{\chi_{k_E}(N_0)\sum_X|(W_1(N_0)v_D,T(X)v_D)|^2
 =q\chi_{k_E}(N_0).}
\end{equation*}

The test value is \(-\chi_{k_E}(N_0)\Lambda(B)\), leaving exactly the minus in \S\ref{loc:rep-3}. Thus Lemma~\ref{calc:255fz} holds including the Jordan boundary; even outer level introduces no additional sign.
\end{proof}

\subsection{Unramified inner field and the inner middle term}\label{loc:rep-6}

\begin{lemma}[The middle sign for an unramified inner field]
For an unramified inner field of even positive level,
the compact middle-term quotient is
\(\chi_{k_E}(-1)\). The arithmetic low Gauss factor
and its rank-two rectifier have the same quotient.
Together with the high shell and endpoint parity,
this gives the signed matching factor also at and
below the inner level.
\end{lemma}

\begin{proof}
At odd inner level the ordinary calculation gives \eqref{eq:calculation-54}.
At positive even level \(r=2j\), the leading upper digit has
square zero, supplying the extra ordinary precision. The middle
quotient in the assertion is the one surviving at \(h\le r\).
If \(h>r\), the normalized endpoint has scalar residue and the
nonzero grade-\(j\) diagonal digit has zero upper-line coefficient.
Thus the inner cut rises to \(j+1\le\lceil h/2\rceil\).
The other cut is \(p-(m-h)\le\lceil h/2\rceil\) in the notation
of \eqref{eq:calculation-54}. The same two toral sums therefore
give one for odd \(h\) and \(\chi_{k_E}(-1)\) for even \(h\).
For the arithmetic check the normalized low residue is in
\(k_E^\times\), hence square in \(k_L^\times\). The parity
factor \((-1)^{m-h}\) from the unramified inner label combines
with \(-\chi_{k_E}(-1)\) at each even height among \(m,h\).
Their product gives precisely the toral quotient, since even
\(m\) requires an unramified base. This calculation also applies
at \(r=0<h\), where the nonidentity diagonal residues have zero
coefficient by the two distinct upper Whittaker characters.

For \(h\le r\), write the normalized low coefficient as \(c\), \(y=\kappa c\), and use the basis \(1,y\). Its matrix is

\begin{equation*}
\fitmath{.982\linewidth}{C=\begin{pmatrix}0&-\kappa Nc\\1/\kappa&\Tr c\end{pmatrix}.}
\end{equation*}

The upper-left entry zero kills the residual diagonal quadratic phase. For \(e_0=E_{12}\), \(f_0=-\kappa E_{11}\), one has \(\langle e_0,f_0\rangle=1\), and direct matrix multiplication gives \(\langle\Ad_y e_0,f_0\rangle=-1\). The one-plane Fourier quotient is therefore \(\chi_{k_E}(-1)\). On the arithmetic side diagonalizing the trace form of \(k_L/k_E\) gives low normalized Gauss sum \(-\chi_{k_E}(-1)\chi_{k_L}(c)\); the low endpoint rectifier is \(-\chi_{k_L}(c)\). Their quotient is the same one-plane sign. The high even-height sum and unramified endpoint parity give \eqref{eq:calculation-51}. The outer even action was removed in \S\ref{loc:rep-5}. This covers Propositions~\ref{calcs:B2.12}--\ref{calcs:B2.15} and Lemmas~\ref{calcs:B2.16}--\ref{calcs:B2.17}.
\end{proof}

\subsection{Inner depth zero}\label{loc:rep-7}

\begin{lemma}[Matching factors at inner depth zero]
At inner depth zero, the finite cuspidal Whittaker
coefficient evaluates to the matching tame Tate
factor. Its minus sign comes from the uniformizer
correction at odd outer level and from the high
quadratic sum at even outer level. The ramified
rectifiers cancel without a residual quadratic
character of the summation variable. The even
outer-level contraction preserves the equality
term by term.
\end{lemma}

\begin{proof}
Here \(t=0\), so both \(R\) and \(h\) are zero. If only
\(R=0\) and \(h>0\), the low factor already has positive
height and the unit detector leaves only the identity residue.
Let \(q_0=|k_E|\), \(\theta\) the regular finite cuspidal parameter, \(y=\kappa\bar\beta\), and \(v\) its upper Whittaker vector with character \(x\mapsto\Psi_E(x/\kappa)\). The residual quotient is

\begin{equation*}
\fitmath{.982\linewidth}{Z=\sum_{u\in k_E^\times}\zeta(u)
 (v,\rho_\theta(y)^{-1}\rho_\theta(\diag(u,1))v).}
\end{equation*}

Insert the finite upper projector into the trace. The relevant matrix has determinant \(u/Ny\), trace \(u(\Tr y-x)/Ny\), and nonzero lower-left entry. The elementary finite cuspidal character formula indexes the sum once by each \(\lambda\in k_L^\times\), with \(u=Ny\,N\lambda\), \(x=\Tr y-\Tr(\lambda^{-1})\): nonsplit roots give the two values, a noncentral Jordan element gives one value, and distinct split roots give zero. Substituting \(\lambda^{-1}/\kappa\) yields

\begin{equation}\label{eq:calculation-57}
\fitmath{.862\linewidth}{Z=-\zeta(N\bar\beta)\theta(\kappa)^{-1}\Psi_L(-\bar\beta)
 q_0^{-1}\sum_{v'\in k_L^\times}
 (\theta(\zeta\circ N))(v')^{-1}\Psi_L(v').}
\end{equation}

Compare the two standard factors of \eqref{eq:calculation-50}
together, so the induction constants from \(L/E\) square to one.
At odd outer level the extracted compact label
\((-1)^{v_L}\theta\) contributes a minus at \(z\) for an
unramified base, since \(v_L z=m\), and at \(z\rho\) for a
ramified base, since \(v_L(z\rho)=m+2\). In the latter case
the two residue rectifiers already cancel before
\eqref{eq:calculation-57}. At even outer level the base is
unramified and \((-1)^m=1\). Instead the high endpoint has
residue \(\kappa\in k_E^\times\), and its normalized quadratic
sum on \(k_L\) is \(-1\). Indeed in a trace-zero basis with
square a nonsquare \(d\) the phase is
\(\Psi_E(\kappa(x^2+d y^2))\), giving
\(\chi_{k_E}(d)\chi_{k_E}(-1)=-1\) since \(k_E\) has square
order. This supplies exactly the minus in the finite quotient.
The even outer action cancels on every \(u\) by
\S\ref{loc:rep-5}, as in Lemma~\ref{calcs:B2.16}.
\end{proof}

\subsection{Full conductor exponents}\label{loc:rep-8}

\begin{lemma}[Conductors of matching repeated quadratic pairs]
A matching pair in the repeated quadratic construction
has common Swan conductor \(4(m+t)/e\) and conductor
\(8+4(m+t)/e\). The endpoint valuations and volume
factors in the native integrals recover the full
spectral-parameter dependence. Additive-character
changes agree because the determinants agree.
\end{lemma}

\begin{proof}
Extend \(v_E\) to \(L\) without renormalizing.
The differences \(M-A,M-A^\sigma\) have valuations \(w+D,w\),
respectively. At equal positive heights regularity of the inner
residue prevents further cancellation. Thus
\((M-A)(M-A^\sigma)=zY\) has valuation \(D+2w\),
and \(B_1B_2^\sigma=z^2B\) has valuation \(2(D+2w)\).
Hence \(v_EY=\gamma,\ v_EB=2\gamma\). At half-integral \(t\)
the elementary divisors have exponents \(i,i+1\). For odd
\(m\) the adjacent coefficient, detector and centred determinant give \(q_E^{-1/2}q_E^{-i}q_E^\gamma=1\). For even \(m\) the detector volumes \(q,q^{-1}\) at integral
and nonintegral \(t\), respectively, cancel the turn or projected
average of Lemmas~\ref{calcs:B2.16}--\ref{calcs:B2.17} and the determinant of Lemma~\ref{calcs:B2.23},
respectively. The exponent removed from additive scaling is

\begin{equation*}
\fitmath{.982\linewidth}{4v_Fz+v_F\det_FM_B=4(D+2w)/e.}
\end{equation*}

Undoing the scale gives Swan \(4(m+t)/e\), hence conductor \(8+4(m+t)/e\). These are actual determinant powers in the integrals. Alternatively retain an arbitrary unramified value in the test and read its Laurent exponent. This recovers the full \(s\)-dependence without assuming conductor compatibility from any higher-rank LLC. Additive scaling follows from the matching determinants.
\end{proof}

\subsection{Nonmatching even-level cyclic projection}\label{loc:rep-9}

\begin{proposition}[The nonmatching cyclic projection at even outer level]
For an unramified outer field at even level, the
projection from the physical type to the nonmatching
cyclic chart is nonzero and retains the actual inner
multiplicity action. Its endpoint acts by the original
compact field label. This remains true at the Jordan
boundary and with an inner depth-zero cuspidal factor.
On the unit endpoint chart, the normalized middle
integral is \(\chi_{k_E}(f(X))\), the multiplier
that converts the compact test character to its
inducing Weil character.
\end{proposition}

\begin{proof}
Assume \(E/F\) unramified and \(m=2b\). The physical semisimple leading coefficient has centralizer \(M_2(k_E)\); its antilinear Heisenberg space has dimension eight over \(k=k_F\). The cyclic quotient used below has dimension twelve. These two spaces are not identified.

Put \(\Delta=m-r\) for an unramified inner field and \(\Delta=m-j\) for a ramified inner field of level \(2j-1\), and \(Q=g_s(M)/\pi^\Delta\), \(s=\pi^ma\). The nonmatching polynomial basis \(1,M,g(M),Mg(M)\) spans

\begin{equation}\label{eq:calculation-58}
\fitmath{.862\linewidth}{\mathcal L_{\rm cyc}=\OO_E+\pi^\Delta\OO_L.}
\end{equation}

Indeed \(g(M)-g_s(M)\) is affine integral and \(M^2=g_s(M)+\Tr_{E/F}(s)M-N_{E/F}s\). In the linear-adapted basis \(1,s,\pi^\Delta Q,\pi^\Delta sQ\), the reduction is

\begin{equation*}
\fitmath{.862\linewidth}{A_0=\begin{pmatrix}S&0\\C&S\end{pmatrix},\quad
 S=M_{\bar s},\quad C=M_c,\quad c=(\bar s-\bar s^\sigma)^{-1}\ne0,}
\end{equation*}

by \(M-s=\pi^\Delta Q/(M-s^\sigma)\). Both its characteristic and minimal polynomials are \(\phi^2\), for the irreducible quadratic polynomial of \(\bar s\).

\proofstep{1}{Centralizer and isotropic reduction}\hypertarget{proofstep:701084}{} 

Solving the commutator equation gives

\begin{equation*}
\fitmath{.982\linewidth}{\mathcal C=k[A_0]=
 \left\{\begin{pmatrix}M_u&0\\M_v&M_u\end{pmatrix}:u,v\in k_E\right\},
 \qquad \dim_k\mathcal C=4.}
\end{equation*}

For \(\omega_A(X,Y)=\tr(A_0[X,Y])\), take

\begin{equation*}
\fitmath{.862\linewidth}{P=\left\{\begin{pmatrix}M_a&0\\y&M_b\end{pmatrix}:
 a,b\in k_E,\ y\in\End_k(k_E)\right\}.}
\end{equation*}

It has dimension eight, contains \(\mathcal C\), and \(P/\mathcal C\) is isotropic. Pairing \([A_0,X]\) against arbitrary lower-left \(y\) first forces \(X_{12}\) to commute with \(S\). Pairing against the independent linear diagonal blocks then forces \(X_{12}=0\), since \(c\ne0\) and the field trace pairing is perfect. The other blocks are unrestricted. Thus

\begin{equation}\label{eq:calculation-61}
 P^\perp=\{X:X_{12}=0\}.
\end{equation}
The quotient \(P^\perp/P\) is the direct sum of the two diagonal
antilinear planes and has dimension four. The physical model has
dimension \(q^4\), the cyclic model \(q^6\), and its
\(P/\mathcal C\)-fixed model \(q^2\).

\proofstep{2}{Whittaker projection and the Jordan boundary}\hypertarget{proofstep:702261}{} 

Project physical Whittaker vectors onto the ordinary trace character of \(M\) on \(K_{b+1}\) in \eqref{eq:calculation-58}. The projection is nonzero: after the integral upper change of basis, factor its variable into an upper rectangle and a block lower factor. The weighted lower block has depth \(b+1+\Delta\), hence is ordinary and cancels the projector character. The upper factor contributes exactly the prescribed Whittaker phase. The projection retains value one at identity.

For \(\Delta>0\), keep the actual inner vector, the outer off-diagonal upper fixed line, and arbitrary vectors on the two diagonal antilinear planes. This is a \(q^2\)-dimensional space. After quadratic-logarithmic correction, \(P\) acts trivially on its projection: the lower block is ordinary, and the linear diagonal blocks act by the determinant twist and inner ordinary trace. Here \(r<m\), or \(j\le m-1\) in the ramified-inner case, gives precisely the required inner bound. Grade \(b\) normalizes the ordinary character at grade \(b+1\), since their commutator has grade \(2b+1=m+1\). After the weighting, the additional upper components fix the retained off-diagonal upper line and the lower components are ordinary. Thus the projection intertwines the two diagonal-plane Weyl actions. It is nonzero, so irreducibility makes it injective on that space.

The radical \(\mathcal C\subset P\) acts trivially. The new grade-\(b\) group therefore acts through the Heisenberg group of \(M_4(k)/\mathcal C\). Its invariant space under \(P/\mathcal C\) is the irreducible \(q^2\)-dimensional two-plane representation tensored with its multiplicity space. Schur's lemma therefore identifies the image just constructed with that representation times one fixed multiplicity vector. Its translates generate the \(q^6\)-dimensional cyclic Heisenberg model with that same vector. Additional translates supply the dimensions; no identification with the original \(q^4\)-dimensional physical model is asserted.

At \(\Delta=0\), necessarily \(L/E\) ramified and \(j=m=2b\). We use the Jordan transport \(T_Z\) of Lemma~\ref{calc:255et}. The allowed strictly upper physical digits form a four-dimensional isotropic space in the eight-dimensional antilinear quotient. Their projection is injective: a kernel element has zero upper-right block, while its diagonal blocks would be linear and strictly upper, hence zero. Its intersection with the strictly lower antilinear plane is zero. Averaging its fixed vector onto lower-plane invariants has squared norm \(q^{-2}\), in particular is nonzero. We use those \(q^2\)-dimensional invariants. The map \(T_Z\) fixes the lower plane and is identity on its orthogonal quotient, so the two diagonal-plane actions on the quotient \(P^\perp/P\) obtained from \eqref{eq:calculation-61} are unchanged. The linear part of \(P\) belongs to the actual inner chain group: diagonal depth \(b\) has shift \(2b=j\), lower-left depth \(b\) has shift \(2b+1\). Thus \(P\)-triviality after the logarithmic correction, and the Heisenberg-generation argument, hold at this boundary as well.

This retains the inner representation as its multiplicity vector, including the finite \(\GL_2(k_E)\) constituent at inner level zero. It does not replace the inner representation by a character on its whole group.

\proofstep{3}{Field endpoint action on the finite quotient}\hypertarget{proofstep:705602}{} 

For \(R=g(M)\), let \(u=g(\bar s)\ne0\). Its reduction is \(\left(\begin{smallmatrix}M_u&0\\M_v&M_u\end{smallmatrix}\right)\). It preserves \(P\), gives two rotations \(u/u^\sigma\) on \(P^\perp/P\), and has determinant one on \(P/\mathcal C\): the lower antilinear part has determinant \(N_{k_E/k}(u/u^\sigma)=1\), and the linear action is unipotent. Its finite Weil restriction is therefore exactly those rotations, with Levi scalar one.

In physical coordinates its compact action is \(\Xi(R)\) times those same rotations. For \(\Delta>0\), its normalized residue is scalar over \(k_E\), so the inner action is central, including the finite depth-zero constituent. For \(\Delta=0\), the ramified-inner field action is its character and the Jordan correction adds only a lower component, invisible on the invariant quotient. The ordinary projector commutes with \(R\). Hence the surviving multiplicity vector has eigenvalue exactly \(\Xi(R)\) after removing the cyclic finite Weil action.

\proofstep{4}{Finite unit-chart determinant}\hypertarget{proofstep:706638}{} 

The source quotient is now twelve-dimensional and the test quotient two-dimensional. Their strictly upper spaces give a seven-dimensional Lagrangian. Cyclicity replaces the regular-field argument: a centralizer element killing the first cyclic vector is zero, and so is one with zero last row, since the last covector is cyclic for the Hessenberg companion.

For \(G=M_X\), \(R=M_{g(M)}\), \(S=-f(G)\), put \(d=\Ad_R\oplus\Ad_S\), \(\iota(Y)=(\diag(Y,0),Y)\), \(\mathcal U=\iota(M_2(k))\). Then \(\mathcal U\) is isotropic, \(\mathcal U\cap\mathcal L=\iota(kE_{12})\), and the volume-normalized local integral is

\begin{equation}\label{eq:calculation-62}
\fitmath{.862\linewidth}{q^4(v,W(d)^{-1}P_{\mathcal U}v),\qquad
 P_{\mathcal U}=q^{-4}\sum_YT(\iota(Y)).}
\end{equation}

The following records the finite determinant rather than assuming that a field calculation automatically extends. Write

\begin{equation*}
\fitmath{.982\linewidth}{A=\begin{pmatrix}G&SH\\H&A_{22}\end{pmatrix},\quad
 G=\begin{pmatrix}0&-n\\1&-p\end{pmatrix},\quad H=E_{12},\quad
 A_{22}=\begin{pmatrix}0&b\\1&-p-a\end{pmatrix},}
\end{equation*}
\begin{equation*}
\fitmath{.982\linewidth}{R=\begin{pmatrix}0&C\\I&D\end{pmatrix},\quad C=S(I-aH),\quad
 D_{21}=-a,\quad D_{22}-D_{11}=a(p+a).}
\end{equation*}

For an upper vector \(X_*=(\left(\begin{smallmatrix}xH&B\\0&yH\end{smallmatrix}\right),zH)\), the five pairing coordinates are

\begin{equation*}
\fitmath{.982\linewidth}{\begin{aligned}
 U_0&=B_{21}-y+z,&
 W_0&=B_{22}+(p-a)y+aB_{21}-pz,&V_0&=y-z,\\
 L_1&=B_{11}-B_{22}-(p+2a)B_{21}+a(x+y),\\
 L_2&=B_{12}+(D_{22}-b)B_{21}-a(p+a)y+D_{22}(y-x).
\end{aligned}}
\end{equation*}

The change from \((B_{11},B_{21},z-x,x,B_{12},B_{22},y)\) to \((U_0,W_0,V_0,L_1,L_2,y,x)\) has determinant \(-1\). The common kernel is two-dimensional and satisfies

\begin{equation*}
\fitmath{.982\linewidth}{R X_{*,4}=\diag(ySHS^{-1},xH)R.}
\end{equation*}

The target complement followed by these kernel images has determinant \(+1\). The five reversed pairings have determinant \(-(\det C)^{-1}\), hence the Weil discriminant is \(+(\det C)^{-1}\). The Fourier and averaging constants are \(q^{5/2}\gamma^3\overline{q^{-5/2}\gamma^{-5}}=1\), because \(\gamma^8=1\). Consequently

\begin{equation}\label{eq:calculation-63}
\fitmath{.862\linewidth}{\eqref{eq:calculation-62}=\chi_k(\det C)=\chi_{k_E}(f(X)).}
\end{equation}

Indeed \(\det C=\det S=\operatorname{Res}(g,f)\).
For the disjoint quadratic residue field this is the norm
of \(f(X)\), since the minus sign occurs twice. For a lower
test one has \(\bar g=Z^2\) and the determinant reduces to
\(\bar f(0)^2\), giving multiplier one. Here the comparison
with \(1\boxplus1\) uses the same nilpotent test digit on
both sides. No field action on that digit is required.
\end{proof}

\subsection{Nonmatching shell comparisons}\label{loc:rep-10}

\begin{proposition}[Signed factors for nonmatching repeated quadratic pairs]
The native compact and arithmetic pair factors agree
for nonmatching quadratic tests of the repeated
quadratic construction, at disjoint equal depth
and at both unequal depths. This includes the first
half-integral higher-test boundary and scalar-leading
higher tests. Let \(D\) be the scalar-minimal source depth.
For a nonmatching supercuspidal test of depth \(t\) over \(F\)
the common conductor is \(8(1+\max(D,t))\). For a generic
test supported on two characters of depths \(t_1,t_2\) it is
\[
 4(1+\max(D,t_1))+4(1+\max(D,t_2)).
\]
There are no inertia invariants. The equality holds with the
full unramified values and hence for every spectral parameter.
\end{proposition}

\begin{proof}
The following are local comparisons of the compact integrals. The source and test are not assumed to be previously matched quartic LLC pairs.

\proofstep{1}{Unramified base, equal and lower depth}\hypertarget{proofstep:710105}{} Suppose first that the base is unramified and the test has equal or smaller depth. 

At disjoint equal depth the ordinary polynomial chart has unit endpoints. At odd outer level the two cell volumes agree, giving

\begin{equation}\label{eq:calculation-64}
\fitmath{.862\linewidth}{\Xi(g(M))^{-1}\lambda_\tau(f(X))^{-1}
 \phi_m(2\Tr_{L/F}M-4\Tr_{E'/F}X).}
\end{equation}

At even outer level its additional multiplier is \eqref{eq:calculation-63}, which changes precisely the compact test character to its inducing Weil character. The native support is justified by \S\ref{loc:rep-9}, with the actual inner multiplicity vector retained.

If \(L/E\) is unramified, both normalized endpoint residues
belong to \(k_E^\times\). At odd \(m\) there is no middle sum.
At even \(m\) write \(k_L=k_E(\sqrt{\delta})\). For a nonzero
coefficient \(a\in k_E\) the trace form is
\(2a(x^2+\delta y^2)\). Its normalized sum is
\(\chi_{k_E}(\delta)\chi_{k_E}(-1)=-1\), since
\(|k_E|=q^2\). Thus the product is one. If \(L/E\) is ramified, the endpoint heights are \(2m\), and the product of their normalized quadratic sums is \(\chi_{k_E}(g(\bar s))\). The inner rank-two rectifier on the endpoint has the same residue quadratic value, so these cancel. The middle law follows directly from

\begin{equation*}
\fitmath{.862\linewidth}{\log_2N(1+u)=\Tr(u-u^2/2)
 \pmod{\pp_E^{m+1}},\qquad u\in\pp_L^m.}
\end{equation*}

Here \(3m\ge2m+1\), and the lower inner coefficient is ordinary on the residual group because \(j\le m\). This is a truncated degree-two group identity, with no division by \(3\), so includes residue characteristic three.

At lower test depth the endpoint ratio \(g(M)/M^2\) is principal. Compare the native pair integral with the test \(1\boxplus1\). The source upper line, quadratic logarithm and full endpoint Weil action agree; in the cyclic chart the reduced test polynomial is \(Z^2\). The weighted diagonal and lower entries of the lower test are ordinary. Thus

\begin{equation}\label{eq:calculation-66}
\fitmath{.862\linewidth}{\frac{w_m(\Pi\times\tau)}{w_m(\Pi)^2}
 =\Xi(M^2/g(M))\lambda_\tau(f(X))^{-1}
 \phi_m(-4\Tr_{E'/F}X).}
\end{equation}

For the arithmetic comparison on a component of \(L\otimes_FE'\), let \(c\) be its ramification degree over \(F\). We use initial and residual depths \(\lfloor cm/2\rfloor+1,\lceil cm/2\rceil\). The lower character is ordinary on the entire residual group since \(2\lceil cm/2\rceil>ct\). Subtracting the Fourier phases cancels it; the common source character need not be linear on the residual digit. The endpoint ratio is principal, hence its tame correction is trivial. The central test factor supplies precisely \eqref{eq:calculation-66}.

\proofstep{2}{Higher tests and the first half-integral boundary}\hypertarget{proofstep:712649}{} Suppose next that the test has greater depth than the source. 

Put \(\ell=\lceil t\rceil\), \(d=\ell-m\), \(\alpha=\pi^dM\). The adapted physical weights are \(0,d,2d+\Delta,3d+\Delta\), with one subtracted from the last pair in the half-integral divided chart. The weighted lower projector is ordinary. At the first boundary \(m=2b,\ell=m+1\), a depth-\(b\) entry from weight zero to weight one gains a physical digit; entry \(32\), which has no such gain, already has depth \(b+1\). The source endpoint is a ground unit times a principal unit, including at \(\Delta=0\), so its action is genuinely scalar.

The native ratio to \(w_\ell(\tau)^4\) consequently has only the source field label, the principal test endpoint ratio \(f(X)/X^4\), and the source additive trace, as in \eqref{eq:calculation-22}. Arithmetically the reference induced from the tame correcting character has determinant one. This follows by local induction in stages: the inner permutation determinant is canceled by the rank-two rectifier, and quadratic induction of dimension two contributes the square of its permutation determinant. Strict tame twisting and subtraction on the initial/residual shells therefore give the identical ratio. The source is already ordinary on the residual shell by \(2\lceil ct/2\rceil>cm\). This includes a scalar-leading higher test.

\proofstep{3}{Ramified base}\hypertarget{proofstep:714011}{} 

For a ramified base and ramified inner field, the four physical orders are distinct modulo four. With \(m=2b-1\), inner odd level \(r=2j-1<2m\), and \(\Delta=m-j\), the physical-to-linear change gains \(2\Delta+1\) on the \(L\)-chain. After the fixed first vector, its error has shift at least

\begin{equation*}
\fitmath{.982\linewidth}{\min(j,2b-1)+2\Delta+1=2b+\Delta\ge2b.}
\end{equation*}

This proves the ordinary upper law and the fixed-vector/covector cuts. In the higher divided chart put \(d=2\lceil t\rceil-m\).
The four weights in half \(L\)-orders are
\(0,d,2d+m-r/2,3d+m-r/2\), with two subtracted from
the last pair. Since \(d\ge1\) and \(m-r/2\ge1/2\), the
differences from \(0,1,0,1\) are nondecreasing, giving
the same lower projection bounds. Each component of
\(L\otimes_F E'\) is unramified over \(L\), since any second
ramified quadratic is obtained from \(E\) by an unramified
quadratic twist. The heights on a component are \(2m,4t\).
For \(t<m/2\) subtract on initial and residual grades
\(m+1,m\), since \(2m>4t\). For \(t>m/2\) they are instead
\(2t+1,2t\), with the source ordinary on the residual group
since \(4t>2m\). In both cases the endpoint ratio is principal.

At disjoint equal depth, let \(u_0,w_0\in k^\times\) be the distinct source and test normalized squares. On the residue algebra of \(L\otimes_FE'\), the quotient of negative test coefficient by source coefficient has square \(w_0/u_0\), with opposite conjugate values. The quotient of residual quadratic sums is

\begin{equation}\label{eq:calculation-67}
\fitmath{.862\linewidth}{\chi_k(N(1-z_0))=\chi_k(1-w_0/u_0).}
\end{equation}

The source endpoint ratio \(g(H)/H^2\) has residue \(1-w_0/u_0\). The inner tame rectifier is quadratic on \(k^\times\), while the outer correction pulled back by norm is trivial on its residue squares, so it cancels \eqref{eq:calculation-67}. The test endpoint ratio has residue \((1-w_0/u_0)^2\), hence contributes no residue sign. All additive phases and endpoints agree. For a ramified base with unramified inner field the component
ramification index over \(F\) is instead two. At disjoint
equality the height is \(m=2b-1\), so the initial and residual
grades are both \(b\) and there is no middle Gauss sum.
The source ratio has ground residue \(1-w_0/u_0\), a square
in \(k_2^\times\), and the test ratio has the square of that
residue in \(k^\times\). Thus both residue corrections are
trivial, as in Lemma~\ref{calcs:B2.11}. At unequal depths use
its ordinary subtraction, with Proposition~\ref{calc:308p}
for the even inner level.

For the nonmatching supercuspidal test the conductor is
\(8(1+\max(D,t))\), with \(D=m/e(E/F)\). It is visible in the native determinant powers. The tensor has the same single break and no invariants. Arbitrary unramified values retained in \eqref{eq:calculation-64}--\eqref{eq:calculation-67} recover the full \(s\)-dependence.

For two characters apply the scalar comparison separately.
A character of depth \(D\) cannot cancel either leading
character of the source, since these form an orbit of size
two and a ground character is invariant. Each twist therefore
has positive slope \(\max(D,t_i)\) in dimension four.
Multiplicativity gives the stated sum of conductors. This
also applies to a special representation, since the absence
of inertia invariants makes the monodromy correction trivial.
For a scalar translate of the source first transfer its twist
to the test.
\end{proof}

\subsection{Compact transfer and intrinsic inverse}\label{loc:rep-11}

\begin{corollary}[Oriented reconstruction in the repeated rows]
\label{cor:odd-oriented-inverse}
Fix one top character \(\vartheta\), with stabilizer \(W_E\),
and let \(\mathcal T_\vartheta\) be the normalized compact
transfer of Lemma~\ref{lem:odd-hecke}. With the full correcting
character \(\alpha_E\) of \eqref{eq:calculation-48}--\eqref{eq:calculation-49}, the maps
\[
 \begin{aligned}
 \mathcal F_\vartheta(\Pi)
  &=\Ind_{W_E}^{W_F}
      \rec_{2,E}
       \bigl(\mathcal T_\vartheta(\Pi)
                     \otimes(\alpha_E\circ\det_E)\bigr),\\
 \mathcal I_\vartheta(Y)
  &=\mathcal T_\vartheta^{-1}
       \bigl(\rec_{2,E}^{-1}(Y[\vartheta])
                     \otimes(\alpha_E^{-1}\circ\det_E)\bigr)
 \end{aligned}
\]
are mutually inverse on the oriented repeated strata.
Here \(Y[\vartheta]\) is the full \(W_E\)-representation on
the \(\vartheta\)-space. Conjugating the orientation conjugates
both maps, so they give a bijection on isomorphism classes.
\end{corollary}
\begin{proof}
Lemma~\ref{lem:odd-hecke} supplies the compact bijection,
with the three positive Cartan normalizations used above.
Its indexed proof retains the middle character at a reversal;
Proposition~\ref{calcs:B2.7}--\ref{calcs:B2.8} include nilpotent leading
parts, the first lattice grade and both inner ramification types.
Support modulo the centre is preserved in both directions.

By Lemma~\ref{calcs:B2.26}, restriction of an induced parameter
has the two summands with distinct top characters
\(\vartheta,\vartheta^\sigma\). Projection to the first
summand and induction are inverse on these oriented classes.
The correcting character is tame and preserves the top space.
To check the domain of the compact inverse, extend the selected
scalar top digit by any \(\mu\) on \(E^\times\). Then
\(Y[\vartheta]\mu^{-1}\) has depth strictly below \(m\).
Scalar equivariance and conductor equality in rank two give
the same drop after inverting rank two and removing the tame
correction. This is exactly the inner condition of
Proposition~\ref{calcs:B2.9}, including a possible nilpotent
part on the compact grade. Replacing \(\mu\) by
\(\mu\kappa\) with \(\Sw_E\kappa<m\) leaves this condition
unchanged. Neither map uses the extension below its top digit.
Bijectivity in rank two and cancellation of the two full
character twists now give
\[
 \mathcal I_\vartheta\mathcal F_\vartheta=\id,
 \qquad
 \mathcal F_\vartheta\mathcal I_\vartheta=\id.
\]
Every operation retains its central and uniformizer action.
The compact transfer and the correction \eqref{eq:calculation-49} transport with
the orientation, proving the last assertion.
\end{proof}

\begin{proposition}[Standard factors and scalar twists for repeated quadratic data]
For the repeated quadratic construction, the corrected
parameter has the same ground central character and
every individual scalar standard factor as the compact
representation. The indexed Hecke correspondence
commutes with scalar twists at or below the outer
depth. The factors and conductors extend both inverse
constructions over the full scalar orbits.
\end{proposition}

\begin{proof}
\proofstep{1}{Standard factors and scalar translates}\hypertarget{proofstep:719018}{} 

The normalizer arrows identify the two compact multiplicity actions after removing the specified finite Weil action. Ground central characters therefore agree. For a scalar twist at or below the outer depth put \(B=\beta+C\), with the ordinary scalar coefficient \(C\). Its normalized reduction is \((a+d)I+R\), invertible and commuting with the chart coefficient. At odd unramified outer level the two single-shell integrals have determinant times volume \(q^{8m}q^{8-16r}=1\) outside, and the corresponding inner product one, since \(m=2r-1\). There is no middle sum.

At even level use the quadratic law of Lemma~\ref{calc:255et}. On the eight-dimensional antilinear quotient the weighted operator is

\begin{equation*}
\fitmath{.982\linewidth}{q^{-4}\sum_X\Psi(E_b(X,X)/2)D_Z(-X)=W(b),
 \qquad b=(a+d)I+R .}
\end{equation*}

The Weyl law shows that the left side implements \(X\mapsto bX\bar b^{-1}\) and has trace one. Its normalized finite Weil implementer has trace one also, as follows explicitly. Triangularize \(R\) as strictly lower triangular, and use \(T_Z\), which commutes with this action, to return to the scalar symplectic form. Choose \(t_0\in k_E^\times\) with norm \(-1\). The subspace consisting of an arbitrary strict lower entry and diagonal \((x,t_0x)\) is an invariant Lagrangian of dimension four. On each of its two \(k_E\)-graded pieces the action is multiplication by \(\lambda=(a+d)/(a^\sigma+d)\ne1\); hence it has no fixed vector and its \(k\)-determinant is \(N(\lambda)^2=1\). In the Schrödinger model the only diagonal contribution to its trace is the origin, and the Levi character there is one. This fixes the scalar of the implementer. The identity cancels the actual \(W(b)^{-1}\) field action in the standard integral. Trace and norm then identify the remaining outer and inner factors. Higher scalar twists subtract the common pure determinant integral on the entire residual shell; the normalized endpoint is a principal unit after removing the ground scalar. This gives all individual standard factors over the unramified base.

For the ramified base, \(m=2r-1\), the two ordinary shells below \(m/2\) have determinant times volume \(q^{4m}q^{4-8r}=1\) and \(q^{2m}q^{2-4r}=1\). Hence the outer/inner scalar ratio is one. Above \(m/2\), subtract the pure determinant integrals at grade \(h+1\); the deviations have grade at least \(h\ge r\), and their compact action removes the same \(\beta\)-term. The pure factors obey

\begin{equation*}
\fitmath{.982\linewidth}{\omega_{E/F}(-1)\varepsilon_E(\mu_E,\psi_E)^2
 =\big(\varepsilon_F(\mu,\psi_F)
        \varepsilon_F(\mu\omega_{E/F},\psi_F)\big)^2
 =\varepsilon_F(\mu,\psi_F)^4.}
\end{equation*}

Thus the native ratio is \(\omega_{E/F}(-1)\) above the outer depth. The correction \(\alpha_E=\xi^{-1}\) has endpoint multiplier \(\omega_{E/F}(-1)\) below, where the determinant has order \(-2m\) and square normalized residue, and multiplier one above, where it has order \(-4h\) and square residue. The quadratic induction constant squared is \(\omega_{E/F}(-1)\). These give exactly the two native ratios. They also show why scalar factors alone cannot select between the two uniformizer values of \(\xi\).

The unramified correction in \eqref{eq:calculation-48} is invisible to every scalar standard factor: the inner endpoint determinant valuation is even. If the inner field is unramified it is already a self-twist, since \((-1)^{v_E(N_{L/E}x)}=1\). The square of either correcting character restricts trivially to \(F^\times\), so determinant compatibility persists.

Ground scalar twisting adds its ordinary coefficient to each chart. At even level its additional raw antilinear action is exactly the quadratic trace correction from the determinant; \(T_Z\), \(W\) and the positive Cartan kernel are unchanged. On linear cosets the outer determinant character is the norm pullback of the inner one. Thus the indexed Hecke correspondence itself commutes with all scalar twists at or below the outer depth. Larger twists are handled by the just-proved factors and their conductor, so both inverses extend over full scalar orbits.
\end{proof}

\begin{corollary}[Extension of the intrinsic inverse along scalar orbits]
The intrinsic inverse of
Corollary~\ref{cor:odd-oriented-inverse} extends from
scalar-minimal representatives to their full scalar
orbits. The extension is independent of the chosen
minimum representative.
\end{corollary}

\begin{proof}
\proofstep{1}{Intrinsic Weil inverse}\hypertarget{proofstep:723524}{} 

Corollary~\ref{cor:odd-oriented-inverse} recovers the full
parameter and compact representation at scalar minimum.
Lower and equal-depth scalar translations commute with its
maps by Proposition~\ref{calcs:B2.9} and the indexed calculation above. If two
minimum representatives were related by a twist of greater
depth, that twist would raise their common minimum depth.
Thus every overlap on the full scalar orbits reduces to the
already treated lower or equal-depth case.
\end{proof}
\subsection{The six families and their scalar translates}\label{loc:odd-all}

\begin{lemma}[Scalar translation of the six families]
The comparisons for the six odd-residue-characteristic
families are compatible with their full scalar orbits.
They retain the complete character of every quadratic
test, including a scalar translate of its minimal
representative. Higher source twists transfer to the
test by tensor covariance.
\end{lemma}

\begin{proof}
Every rank-two irreducible in odd residue characteristic has a tame quadratic inducing presentation after taking its scalar-minimal core. A scalar twist is inserted by multiplying the inducing character by its norm pullback. In the native high-test chart, it replaces \(X\) by a ground scalar plus the weighted minimal coefficient. The lower factor remains in the genuine type's ordinary group, and the scalar determinant law is valid at the displayed initial grade. Thus the formula includes the full test character, not merely its minimal representative.

On the source side, translating a regular quartic residue coefficient by a ground scalar preserves its degree four. A fractional odd-Swan source depth cannot be cancelled by an integral scalar depth. In the \(e=f=2\) family the nonscalar normalized square remains outside the ground residue field under lower scalar translations. Higher source twists are transferred to the test by tensor covariance. Consequently the comparisons are compatible on the full scalar orbits.
\end{proof}

\begin{proposition}[Full pair factors in odd residue characteristic]
For the odd-residue-characteristic constructions above,
the central signed equalities extend to every spectral
parameter, every nontrivial additive character and every
generic quadratic test. The pair Euler factors and their
duals are one.

In each of the three regular positive-depth families, let
\(D\) be the depth of a scalar-minimal source. For a
supercuspidal quadratic test of depth \(t\) the common
conductor is \(8(1+\max(D,t))\). For a generic test with
cuspidal support consisting of two characters of depths
\(t_1,t_2\), it is
\[
 4\bigl(1+\max(D,t_1)\bigr)+4\bigl(1+\max(D,t_2)\bigr).
\]
For a scalar translate of the source first transfer the twist
to the test. A pair of depth-zero supercuspidals has conductor
\(8\).
\end{proposition}

\begin{proof}
For a supercuspidal test the comparisons include every
unramified twist of the test. Twisting by \(|\det|^z\)
replaces \(s=1/2\) by \(s=1/2+z\) on both sides. Thus the
central identities give equality of the conductor exponents,
including in the repeated rows. The labels give equality of
the determinant characters. Lemmas~\ref{rev-unequal-ranks}
and~\ref{rev-all-normalizations} now give the Euler factors,
additive changes, duals and extension to generic tests.

For the explicit conductors, unequal depths give the larger
tensor slope. At equal positive depth the unramified quartic
leading orbit cannot meet the inverse of an orbit of size at
most two. For \(e=f=2\) the squared leading digit lies in
\(k_2\setminus k\), whereas a quadratic test of the same depth
has squared digit in \(k\). The totally ramified odd-Swan
depth cannot equal a quadratic depth. Thus in all three cases
the irreducible test gives slope \(\max(D,t)\) in dimension
eight. Each character in a two-character support contributes
the analogous exponent in dimension four. For a special
representation the monodromy correction vanishes because
the character twists of the source have no inertia invariants.
Finally a depth-zero tensor is tame with zero inertia
invariants by Lemma~\ref{rev-unequal-ranks}, giving conductor
eight.
\end{proof}

\subsection{The inverse in odd residue characteristic}

\begin{theorem}\label{thm:oddnative}
For every local field \(F\) of odd residue characteristic the direct construction
is bijective and preserves determinants and the individual
local factors for the tests of ranks one and two.
\end{theorem}
\begin{proof}
At a scalar minimum of depth zero use the finite construction
and Propositions~\ref{calc:308b}--\ref{calc:308d}. At positive
depth the alternatives of Proposition~\ref{calc:308k} and
Lemma~\ref{calc:255oo} agree on the two sides. The four distinct
leading characters give the regular constructions of
Propositions~\ref{calc:308f}--\ref{calc:308j}. In the remaining
case the two leading spaces recover the quadratic base and
the oriented inverse of Corollary~\ref{cor:odd-oriented-inverse}.
Conjugation exchanges the two orientations and gives the same
inverse over \(F\).

The preceding scalar-orbit comparisons now allow one to undo
the minimizing twist. Two choices of minimum differ by a twist
of depth at most the minimum, since a deeper twist raises it.
The compatibility just proved therefore identifies the two
extensions, as in Proposition~\ref{prop:glue-choices}. The
preceding proposition gives the asserted factors.
\end{proof}

\chapter{Reduction to scalar minima in residue characteristic two}\label{ch:scalar-minima}

Suppose now that the residue characteristic is two. We call such a
field dyadic, specifying its characteristic when necessary. We use the uniformizer $T$ as a series coordinate only over $k((T))$.
We determine which Swan conductors can occur at the minimum of a
scalar-twist orbit. Proposition~\ref{prop:glue-choices} gives the
criterion that allows us to pass from these minima to the full
supercuspidal correspondence.

\section{Scalar minima and the last nontrivial ramification group}\runningguide{Part \thepart\quad\S\thesection\qquad Scalar minima and the last nontrivial ramification group}
\label{sec:common}
\subsection{Tame induction and scalar minima}

\begin{lemma}[Canonical tame induction]
\label{lem:canonical-tame-induction}
Let \(B\) have residue characteristic two and let \(U\) be a Weil representation whose restriction to inertia is irreducible. Write

\[
 \dim U=2^{a_{\mathrm{wild}}} e_{\mathrm{tame}},\qquad e_{\mathrm{tame}}\text{ odd}.
\]

There is a totally tamely ramified extension \(E/B\) of degree \(e_{\mathrm{tame}}\) and a representation \(V\) of \(W_E\), of dimension \(2^{a_{\mathrm{wild}}}\), whose restriction to wild inertia is irreducible, such that

\[
 U\simeq\Ind_{W_E}^{W_B}V.
\]

The pair is unique up to \(W_B\)-conjugacy, and \(\Sw_E(V)=\Sw_B(U)\). This is an isomorphism of Weil representations, including Frobenius.
\end{lemma}
\begin{proof}
By the cyclic-quotient argument in the proof of
Proposition~\ref{prop:tame-split}, the restriction of $U$ to
wild inertia is a single odd orbit with multiplicity one.
Each constituent has degree a power of two. The dimension
identity therefore gives $e_{\mathrm{tame}}$ constituents of
dimension $2^{a_{\mathrm{wild}}}$.

Choose one isotypic subspace and let \(H\) be its stabilizer in \(W_B\). Inertia is transitive on the constituents, so \(W_B=I_B H\); in particular \(H\) maps onto the unramified quotient. It contains wild inertia and has index \(e_{\mathrm{tame}}\). It is the Weil subgroup of a totally tamely ramified degree-\(e_{\mathrm{tame}}\) extension. The action on the chosen subspace defines \(V\); induction on the translates of this subspace gives the asserted arithmetic isomorphism. Changing the constituent conjugates the pair.
Conversely, for any such presentation of $U$, the inducing
space restricts irreducibly to $P_E=P_B$. Multiplicity one makes
it one of these subspaces, and equality of indices identifies
$W_E$ with its stabilizer. The tame induction formula gives the
Swan assertion since the residue degree is one.
\end{proof}

\begin{lemma}[Frobenius-invariant additive characters]
\label{rev-frobenius-character-count}
Let \(k'/k\) be an extension of finite fields, \(q=|k|\), and
\(a\in k'^\times\). If an additive subgroup \(A\subset k'\) is
stable under \(\varphi(x)=ax^q\), it has at most \(q\)
\(\varphi\)-invariant complex characters.
\end{lemma}
\begin{proof}
The characters in question are the dual of \(A/(\varphi-1)A\).
Since \(A\) is finite, their number equals the size of the kernel
of \(\varphi-1\) on \(A\). Its elements are roots of the nonzero
polynomial \(aX^q-X\), of degree \(q\).
\end{proof}

\begin{proposition}
\label{prop:scalar-untwist-integral}
Let $F$ be any nonarchimedean local field and let $R$ be a
finite-dimensional Weil representation whose restriction to
wild inertia is irreducible. Suppose its positive break
${b_R}$ is an integer. There is a character $\chi$ of $W_F$,
of Swan conductor exactly ${b_R}$, such that $R\otimes\chi^{-1}$
has break strictly less than ${b_R}$.
\end{proposition}
\begin{proof}
An unramified twist makes the image of $R$ finite and does
not affect the assertion. Choose $q$ finite-order characters
$\chi_1,\ldots,\chi_q$ of $F^\times$, trivial on
$U_F^{{b_R}+1}$, whose restrictions to
$U_F^{b_R}/U_F^{{b_R}+1}$ are all its characters. Such extensions
exist because characters of a subgroup of a finite abelian
group extend to the group; their uniformizer values may be
chosen to be one. Every ratio of two distinct chosen
characters has Swan conductor exactly ${b_R}$, by local class
field theory.

Adjoin the finite extensions cut out by all these characters
to the extension cut out by $R$, and call the resulting
Galois group $G$. Compatibility of upper ramification groups with
quotients \cite[Chapter~IV]{SerreLF} implies that the last upper break of $G$ is still
${b_R}$, and that the $q$ restrictions $\chi_i|_{G^{b_R}}$ are
distinct. They are all $G$-invariant.

Write $G^{b_R}=G_N$ in lower numbering, so $G_{N+1}=1$ and
$N\ge1$. The standard lower ramification embedding identifies
$G_N/G_{N+1}$ with an additive subgroup $A$ of the residue
field $k'$ of the extension. Under this embedding, a lift
of arithmetic Frobenius acts as
\[
 x\longmapsto a x^q
 \qquad(a\in k'^\times).
\]
Lemma~\ref{rev-frobenius-character-count} bounds
the number of Frobenius-invariant characters of $A$ by $q$,
and hence gives the same bound for its $G$-invariant characters.
The $q$ distinct class-field restrictions already constructed
therefore exhaust all $G$-invariant characters of $A$.

The commutator inclusion $[G_1,G_N]\subset G_{N+1}$ makes
$G_N$ central in wild inertia. Irreducibility and Schur's
lemma show that it acts on $R$ through one scalar character.
This character is $G$-invariant, and is consequently one of
the $\chi_i|_{G_N}$. Twisting by its inverse kills the last
ramification group and strictly lowers the break. Undoing
the preliminary unramified twist gives the same assertion
for the original $R$.
\end{proof}

\begin{proposition}[Twist-minimal Swan conductors]\label{rev-twist-minimal}

Let $R$ be a four-dimensional Weil representation over
a field of residue characteristic two. Suppose its restriction to inertia is irreducible.
Its scalar-twist orbit has a representative of positive
Swan conductor either odd or congruent to two modulo four.
Every representative in either of these two ranges is
twist-minimal. In particular, the positive ranges are odd
Swan and $2r_\Sigma$ with $r_\Sigma$ odd; the smallest even value is two.
\end{proposition}
\begin{proof}
By Proposition~\ref{prop:tame-split}, $R$ remains irreducible on
wild inertia.

Inertia irreducibility makes $R$ isoclinic. If its Swan
conductor is divisible by four, its break is an integer,
and Proposition~\ref{prop:scalar-untwist-integral}
strictly decreases its Swan conductor. Iteration terminates
because Swan conductors are nonnegative integers. The
terminal Swan conductor cannot be zero: an irreducible
representation of tame inertia has dimension one.
It is therefore positive and not divisible by four.

Conversely, if the Swan conductor is not divisible by four,
the single break is nonintegral. A scalar character has
integral break. Lemma~\ref{lem:unequal-breaks} shows that such a scalar
twist can preserve or increase this break,
but cannot decrease it. This proves twist-minimality.
\end{proof}

\begin{lemma}[Scalar minima for compact types]
\label{rev-even-automorphic-minimum}
For a quartic supercuspidal representation with trivial unramified self-twist group, a representative of positive Swan conductor is scalar-twist minimal exactly when its Swan conductor is not divisible by four.
\end{lemma}
\begin{proof}
By Proposition~\ref{prop:quartic-automorphic-self-twists} the
parameter field $E=F[\beta]$ is totally ramified quartic. Its
ideal chain has period four. Write $\mathfrak A$ for the chain
order and $\frP$ for its radical. At level $n>0$ the
depth is $n/4$ and the Swan conductor is $n$ by
Lemma~\ref{lem:quartic-analytic-swan-depth}. Use an additive
character $\psi$ of conductor ideal $\pp_F$ in the stratum.

For $h\ge1$, the top unit character of a scalar twist of Swan $h$
has the form $1+y\mapsto\psi(Cy)$ on $U_F^h$ with $v_F(C)=-h$.
On $1+\frP^{4h}$ its determinant pullback is
\[
 1+w\longmapsto\psi\bigl(C\tr_F w\bigr),
\]
since $\frP^{4h}=T^h\mathfrak A$ and all higher terms of
the determinant belong to $T^{2h}\OO_F$.

If $n=4h$, choose $C=T^{-h}c$ with $c\in\OO_F^\times$ lifting
the residue of $T^h\beta$ in $k_E=k$. Then
$\beta-C\in\frP^{1-n}$, so the displayed character equals
the stratum character on $1+\frP^n$ by
$\tr_F\frP\subset\pp_F$. Extend the unit
character to $F^\times$. Its inverse twist has a vector fixed by
$1+\frP^n$ and hence depth at most $(n-1)/4$.

Now let $h=\Sw(\chi)$ and $4h\ne n$. If $4h<n$, then
$\det(1+\frP^n)\subset U_F^{\lceil n/4\rceil}$, so
the twist retains the top stratum of level $n$. Indeed, in a
basis adapted to the full chain, $w\in\frP^n$ shifts each
lattice by at least $n$ steps. A product in any principal minor
of degree $j$ has valuation at least $\lceil jn/4\rceil$, since
the basis indices cancel around each cycle.
If $4h>n$, the original type vector is fixed by
$1+\frP^{4h}$, so the twist contains the scalar stratum
of level $4h$ displayed above.

Both strata are fundamental. For $L=\max(n,4h)$ and the
corresponding coefficient $B=\beta$ or $C$, the coset
$B+\frP^{1-L}=B(1+\frP)$ contains only invertible
elements. Since $B$ shifts the full chain onto itself by $-L$,
the single determinant shell in the proof of
Lemma~\ref{lem:quartic-analytic-swan-depth} gives twisted Swan
conductor $L=\max(n,4h)$ at unequal depths. Since $h$ is integral, this proves minimality
whenever $4\nmid n$.
\end{proof}

\subsection{The last character of a tensor product}

\begin{lemma}[Tame variation and the last ramification group]
\label{lem:tame-tensor-drop}
Let \(F\) be a local field of residue characteristic \(p\), with
additive character of conductor ideal \(\pp_F\).
For wild \(V\) write
\[
 D_V(\mu)=\eps(V\mu)/\eps(V)=\mu(c_V)^{-1}
 \quad(\mu\text{ tame}),\qquad c_V\in F^\times/U_F^1 .
\]
Suppose irreducible \(V_i\) of ranks \(n_i\) powers of \(p\)
have the same positive slope \(h\) and scalar action of \(I_F^h\).
Put \(N=\max_i n_i\). The inequality
\(\Sw(\bigotimes_i V_i)<h\prod_i n_i\) holds if and only if
\begin{equation}\label{eq:common-terminal-digit}
 \sum_i\operatorname{in}(c_{V_i}^{N/n_i})=0
 \quad\text{in }\pp_F^{-Nh}/\pp_F^{1-Nh},
\end{equation}
where \(\operatorname{in}\) denotes the initial class.
In residue characteristic two, for ranks four and two this
gives \(D_V=D_Q^2\) whenever \(\Sw(V\otimes Q^\vee)<8h\).
\end{lemma}
\begin{proof}
We use trace additive characters on extensions.
For a representation \(X\) without tame constituents,
\cite[Theorem~4.6]{DeligneHenniart} gives the character \(D_X\)
on tame twists, with \(v_F c_X=-\Sw X\) by unramified variation.
For a tame extension \(K/F\) and a tame \(\lambda\) of \(K\),
\[
 D_{X|_{W_K}}(\lambda)=\lambda(c_X)^{-1}.
\]
Indeed \(\Ind_{K/F}\lambda-\Ind_{K/F}1\) has rank zero,
is tame, and has determinant \(\lambda|_{F^\times}\)
by transfer. Apply induction in dimension zero and the same theorem.
If \(X\) has one positive slope and all breaks of \(B\) are smaller,
then \(D_{X\otimes B}=D_X^{\dim B}\) by
\cite[Theorem~4.9]{DeligneHenniart}, applied with \(B-\dim B\)
and the tame character minus one. Their highest breaks sum to
less than the slope of \(X\).

Here is the precision of these two arguments. For \(X\) of slope
\(h>0\), refine \(c_X\) to \(\gamma_X^{-1}\) from the proof of
Lemma~\ref{lem:loc-signed-descent}, determined modulo
\(U_F^{\lceil h/2\rceil}\) by all twists of Swan \(<h/2\).
For a tame extension of ramification index \(e_0\), the same
element works on characters of Swan \(j<e_0h/2\) upstairs.
Indeed positive ramification groups fix every coset and the upper
index becomes \(e_0v\), so the induced difference has breaks at
most \(j/e_0<h/2\). Transfer gives the assertion, with the full
upstairs precision since \(e_0\lceil h/2\rceil\ge\lceil e_0h/2\rceil\).
For \(X\otimes B\) the refinement \(c_X^{\dim B}\) works on twists
of Swan \(j<\min(h/2,h-\beta(B))\), where \(\beta(B)\) is the
largest break. The two-perturbation inequality is exactly
\(j+\beta(B)<h\). In the wild step below we use only tame twists.

The joint projective image is finite, since a Frobenius power
centralizes each finite inertia image and hence acts by scalars.
Take \(K/F\) corresponding to the preimage of the joint wild
image, and \(D/K\) cut out by the joint projective kernel.
Then \(K/F\) is tame and \(D/K\) is totally ramified of
\(p\)-power degree \(b\). Its permutation representation has
breaks strictly below \(e(K/F)h\) by the scalar hypothesis.
Every tame character \(\mu\) of \(D\) is \(\lambda\circ N_{D/K}\)
since the residue norm is the \(b\)-th power and the residue
degree is one. By induction and the two identities just proved,
\[
 D_{V_i|_{W_D}}(\mu)=D_{V_i|_{W_K}}(\lambda)^b
                    =\mu(c_{V_i})^{-1}.
\]
On \(W_D\) each \(V_i\) is \(n_i\) copies of a line. For its
ordinary coefficient \(a_i\) the Tate formula therefore gives
\(a_i^{n_i}\equiv c_{V_i}\) multiplicatively modulo \(U_D^1\).
To check the valuation put \(e=e(D/F)\) and
\(d=v_D(\mathfrak D_{D/F})\). The slope on \(D\) is the last
upper index \(h_D\) corresponding to \(h\). Since the projective
kernel contains \(I_F^h\), Herbrand gives
\(I_D^{h_D}=I_F^h\). The different formula on this last linear
interval gives \(h_D=eh-(d-e+1)\). Indeed, writing \(G\) for
\(\Gal(D/F)\), the lower break integral
\(\int_0^\infty(|G_t|-1)\,dt=d-(e-1)\) is already exhausted
at \(h_D\). The trace character has conductor ideal
\(\pp_D^{e-d}\). Hence each ordinary coefficient has valuation
\(e-d-h_D-1=-eh\). Now
local reciprocity identifies multiplication of its characters
with addition of these leading coefficients. The \(N\)-th
power is additive and injective on the corresponding graded
line. The ground graded line embeds into that of \(D\), proving
\eqref{eq:common-terminal-digit}. In residue characteristic two
duality preserves the leading digit, since it negates \(a_i\).

The scalar hypothesis holds for a wild-irreducible representation
by the lower numbering commutator bound. In particular an irreducible
quadratic of odd Swan in residue characteristic two is irreducible on
inertia, since an unramified induction degree divides the Swan,
and then on wild inertia by the odd cyclic tame quotient.
\end{proof}

\begin{corollary}[Tame variation from one strict drop]\label{cor:one-drop}
Let $V,T_0$ be irreducible of dimensions $n,a$ and the same
positive slope $h$ over a local field of residue characteristic $p$.
Suppose $I_F^h$ acts on $T_0$ by scalars and $a$ is a power of
$p$ dividing $n$. If
\[
                 \Sw(V\otimes T_0^\vee)<nah,
\]
then $D_V(\nu)=D_{T_0}(\nu)^{n/a}$ for every tame $\nu$.
Here $D$ denotes the quotient of epsilon factors as in
Lemma~\ref{lem:tame-tensor-drop}.
\end{corollary}
\begin{proof}
The drop gives a nonzero isotypic subspace of $V$ for the last
character of $T_0$. This character is invariant, so irreducibility
makes that subspace the whole space. Both
$A=T_0^\vee\otimes T_0$ and $B=V\otimes T_0^\vee$ now have smaller
breaks. We apply the smaller-break identity in the proof of
Lemma~\ref{lem:tame-tensor-drop} to $V\otimes A=T_0\otimes B$.
It gives $D_V^{a^2}=D_{T_0}^{na}$. On residue characters $a^2$ is
invertible modulo $q-1$. On unramified characters the equality
before powering follows directly from the conductor exponents,
since both dimension and Swan conductor have ratio $n/a$.
\end{proof}

Only the second factor needed a scalar terminal action in this
corollary. The hypothesis in the application of
\cite[Theorem~4.9]{DeligneHenniart} is the strict bound for the
sum of two breaks, those of the smaller factor of virtual dimension
zero and of the tame difference. A bound by half the original
slope would discard some of the tests.

\subsection{Recovering a field character from finite sums}

\begin{lemma}[Rigidity of a character average]\label{lem:integral-trace}
Suppose $I_r\in\{0,1\}$ for every positive integer $r$ and
$I_r=\sum_{j=1}^c n_j\alpha_j^r$ with $n_j\in\Z$ and
$\alpha_j\in\C^\times$. If $I_1=1$ then $I_r=1$ for every $r$.
\end{lemma}
\begin{proof}
Let $G$ be the multiplicative subgroup generated by the $\alpha_j$
and put $z=\sum n_j[\alpha_j]\in\Z[G]$. All evaluations
$[g]\mapsto g^r$ kill $z^2-z$. Combining like terms leaves a
Vandermonde system with distinct nonzero bases, whence $z^2=z$.
Write $G=D\times\Z^b$ with $D$ finite. Evaluating at each character
of $D$ gives an idempotent in a Laurent polynomial domain over
$\C$, hence zero or one. The coefficient of the identity in $z$
is the mean of these answers. Its integrality forces unanimity.
Evaluation at $r=1$ selects one.
\end{proof}

The integer multiplicities matter. The indicator
$I_r=(1-(-1)^r)/2$ satisfies $I_1=1$ and $I_2=0$. In applying the lemma one must first remove
the denominators of the character average. In \S\ref{app:A1} this is
done by summing the characters before taking the trace of
Frobenius. The remaining inverse powers of $q^r$ change the bases
$\alpha_j$, leaving their multiplicities integral.

\begin{lemma}[Characters of finite unit quotients]\label{lem:finite-log}
Let $B$ have residue characteristic two and $A=W(k_B)$. Fix a
prime element $\varpi_B$ and a character $\lambda$ of
$U_B^1/U_B^{h+1}$. There are coefficients $c_i\in A[1/2]$ such
that for every finite unramified $B'/B$ and every
$g\in 1+X W(k_{B'})[X]/(X^{h+1})$,
\[
 \lambda\bigl(\Nm_{B'/B}g(\varpi_B)\bigr)=
 \psi_{\mathbf Q_2}\left(\Tr_{W(k_{B'})[1/2]/\mathbf Q_2}
               \sum_{i=1}^h c_i[X^i]\log g\right).
\]
Here $\psi_{\mathbf Q_2}$ is fixed and nontrivial. In characteristic
two the coefficients of $g$ are reduced in the coefficient field
before evaluation on the left.
\end{lemma}
\begin{proof}
Evaluation gives a surjection of the truncated multiplicative
group onto the unit quotient by successive choice of digits.
In the rational algebra with $X^{h+1}=0$, logarithm and
exponential are finite polynomials inverse to each other.
The logarithm of the integral group is a compact open additive
lattice, since these polynomials are continuous and have identity
linear term. Its characters are restrictions of trace characters
on the rational vector space. This gives the $c_i$ over $B$.
Evaluate the product of all residue conjugates of $g$ and take
its formal logarithm. The resulting sum is the coefficientwise
trace, giving the same $c_i$ over $B'$. All denominators have
occurred in the nilpotent polynomial algebra.
\end{proof}

\begin{lemma}[The two Fourier identities on field units]
\label{lem:two-Fourier}
Let $K$ be a local field with residue cardinality $N$ and let
$\psi$ have conductor ideal $\pp_K$. Suppress the subscript on
$U^j_K$. Fix $1\le\ell\le a$ with $\ell+a=S+1$. Suppose
$v_K(c_i)=-S$ and
\[
 f_i(x)=\theta_i(x)^{-1}\psi(-c_i(x-1)),\qquad
 I_i(\zeta)=N^{-(a-\ell)/2}
              \sum_{U^\ell/U^a} f_i(x)\zeta(x)^{-1}
\]
for two unitary characters $\theta_i$ satisfying $f_i|_{U^a}=1$.
All these transforms have modulus one. Suppose
$\ell\le b\le k\le a$, $b+k=S+1$, and $f_i|_{U^k}=1$.
As $\zeta$ varies over the characters trivial on $U^k$, the ratio
$I_2(\zeta)/I_1(\zeta)$ is constant if and only if
$f_2(x)=f_1(x)$ for every $x\in U^b$. The product
$I_1(\zeta)I_2(\zeta)$ is constant if and only if
$f_2(x)=\overline{f_1(x^{-1})}$ for every $x\in U^b$.
In either case the constant is one.
\end{lemma}
\begin{proof}
We use
\[
 f_i(xz)=f_i(x)f_i(z)\psi(-c_i(x-1)(z-1)).
\]
This first proves that $f_i$ descends. In the absolute square
set $x=zy$. In the affine variable $y-1$ the inner sum vanishes
unless $v_K(z-1)+\ell>S$, or $z\in U^a$. This class gives
$N^{a-\ell}$ before normalization. Next sum first on $U^k/U^a$.
Only $U^b$ survives, with multiplicity $N^{a-k}$. As
$a-k=b-\ell$, the new transform is the unitary transform on
$U^b/U^k$. Every character of this group extends to $U^\ell/U^k$.
For the second identity use $\overline{I_1}=I_1^{-1}$ and change
$x$ to $x^{-1}$. Inversion proves both assertions and evaluation
at $x=1$ fixes each constant.
\end{proof}

\begin{lemma}[Specialization and descent of trace phases]\label{lem:bounded-diff}
Let \(k'\) be a finite field of characteristic two.
\begin{enumerate}
\item If a function \(g\) on \(k'\) with values in an abelian
group has trivial multiplicative differences of order \(D+1\),
\(|k'|>2^D\), and \(g=1\) off zero, then \(g(0)=1\).
\item Write \(k'=\mathbb F_{2^N}\), \(W_N=W(k')\). At fixed
precision \(b\) consider the exponent of a phase of order dividing
\(2^b\), written additively as
\[
 E_N(X)=\Tr_{W_N/\mathbb Z_2}
              \sum_{\alpha}c_\alpha[X]^\alpha\pmod {2^b},
 \qquad c_\alpha\in W_N .
\]
Here brackets denote Teichm\"uller lifts. Allow a fixed finite
set of exponent vectors, including negative powers only in
coordinates restricted to \(k'^\times\). Bounded inverse
Frobenius powers are allowed after a common change of variables.
For \(N\) sufficiently large, constancy outside at most \(C\)
values in one coordinate implies constancy on its whole domain.
The bound on \(N\) depends only on \(C\) and the exponent set.

\item Suppose the coefficients come from one fixed \(W_n\) for
\(n\mid N\). If \(E_N\) vanishes on the torus for arbitrarily
large \(N\), all the nonconstant terms cancel under trace in
every extension. The whole exponent vanishes in every extension
if the constant has zero base trace. This last condition follows
if one of the sufficiently large degrees \(N/n\) of vanishing
is odd.
\end{enumerate}
\end{lemma}
\begin{proof}
For the first assertion take differences at zero in \(D+1\)
independent directions over \(\mathbf F_2\). Only the empty sum
is zero, and its exponent is \(1\) or \(-1\).

For the second, fix the other coordinates and subtract the
constant in \(\mathbb Z/2^b\). On the multiplicative group
the Fourier support over \(W_N/2^b\) has size at most
\(1+N\#\{\alpha\}\), by expansion of the trace. Hence for large
\(N\) there are \(C\) consecutive missing frequencies modulo
\(2^N-1\). If there are \(s\le C\) exceptional nonzero points,
the first \(s\) of these equations form a Vandermonde system
in their values, up to invertible column factors. Its determinant
is a unit by reduction modulo two. Thus all these values vanish.
If zero is allowed, the constant Fourier coefficient is the
value there, since no bounded nonzero power times \(2^i\) is
zero modulo \(2^N-1\) for large \(N\). This argument takes
place in a single field and does not divide by its degree.

For the last assertion write every nonzero vector as
\(2^j\beta\), with some coordinate of \(\beta\) odd. By trace
invariance, collect at \(\beta\) the coefficient
\[
 B_\beta=\sum_{j\ge0}\varphi^{-j}c_{2^j\beta},
\]
where \(\varphi\) is Witt Frobenius and absent terms are zero.
For large \(N\) the reduced vectors have disjoint doubling
orbits of length \(N\). Indeed in an alleged coincidence exchange
the vectors if necessary so that the shift is at most \(N/2\).
The congruence is then an equality in integers by boundedness,
and the odd coordinate forces shift zero. The Fourier coefficient
at \(\beta\) is therefore \(B_\beta\) itself. The torus has odd
order, so inversion gives \(B_\beta=0\bmod 2^b\), already
over \(W_n\). This cancellation is valid also at small degrees
and at every allowed zero coordinate. The remaining exponent
is \((N/n)\Tr_{W_n/\mathbb Z_2}c_0\) modulo \(2^b\).
\end{proof}

We record two uses of the proof. A lift of a sum of digits may be
expanded to the required precision by lifting the sum by ring
addition, taking its \(2^b\)-th power and applying inverse
Frobenius \(b\) times. The error, initially divisible by two,
then vanishes modulo \(2^b\). All supports remain bounded at
fixed precision.

If the phase is additive in a free digit \(z\), fix the other
digits first. Its exponent has the form
\(2^{b-1}\Tr_{k'/\mathbf F_2}(\lambda z)\) by trace duality.
Subtracting this expression and using the same orbit calculation
leaves only the orbit of \(z\) in the original exponent. Thus
\(B_1=2^{b-1}[\lambda]\bmod 2^b\). Its last Witt digit recovers
\(\lambda\) by a fixed inverse Frobenius, so the dual digit
is polynomial after perfection whenever the coefficients are.
For a generic identity apply the second assertion to its
defect, including the additivity defect, before extracting
the digit. Constants in comparisons of two phases must always
be fixed separately.

\begin{lemma}[Bounded additive differences in Witt coordinates]
At fixed Witt length, a polynomial of bounded degree in
Teichm\"uller representatives has bounded additive difference
degree in the residue variable, uniformly in the finite residue
extension. Trace and application of a character preserve this bound.
\end{lemma}
\begin{proof}
At length one each difference lowers the degree in the variable
by at least one, unless the difference vanishes. At greater
length, first kill the initial coordinate by this procedure.
The result lies in the image of Verschiebung. Its remaining
coordinates have bounded polynomial degree in the variable
and directions by the Witt addition laws. Inverting Verschiebung
on its image and applying induction proves the assertion.
Trace is additive, and a character takes additive differences to
multiplicative differences.
\end{proof}

When a specialization changes the conductor, apply
Lemma~\ref{lem:two-Fourier} separately at each conductor.
For example, keep $b$ fixed and take $k_i=S_i+1-b$ at the
two values $S_i$, subject to the hypotheses of that lemma.
The pointwise identity to be specialized is on the same $U^b$.
At the special value one must check that both functions are
trivial on the new $U^{k_i}$ before passing back to the
transforms. The two quotients can have different orders.

\subsection{The quadratic approximation in a quartic field}
The following calculation works before any stationary equation
has been chosen. In particular $E/F$ need not be separable.
We use the character of conductor ideal $\pp_F$ and the chain of
the powers of $\pp_D$. A character ordinary at $\Gamma$ on a
specified unit group takes $1+x$ there to
$\psi_F(\Tr_{E/F}(\Gamma x))$.

\begin{lemma}[Quadratic approximation and restriction to field units]
\label{lem:quartic-common-restriction}
Let \(D/F\) be totally ramified of degree four over a local field
of residue characteristic two, with uniformizer \(T\) of \(F\).
Suppose \(D=F[\beta]\), \(v_D\beta=-2m\), \(m=2l+1>0\).
Put \(X=T^{l+1}\beta\). For a monic quadratic \(f\) maximizing
\(t=v_D(f(X)/T)\), the polynomial is Eisenstein, \(t\) is positive
and odd, and
\[
 k_0(\beta,\mathfrak A)=t-2m
\]
for the full lattice chain of \(D\), with radical \(P\).
Write \(E=F[x]\), \(f(x)=0\), and \(\Gamma=T^{-l-1}x\).
Suppose \(u=2m-t>0\) and \(j=(u+1)/2\).
We use a chain-compatible quadratic approximation with
\(M_\beta-\Gamma\in P^{-u}\), and let \(\alpha\) be its
recursive determinant character, ordinary at \(\Gamma\) on
\(U_E^{l+1}\). Write \(\theta\) for the recursive character on
\((1+P_E^j)(1+P^{m+1})\), where \(P_E^j=P^j\cap\End_E(D)\).
For \(y\in\pp_D^j\) take any \(E\)-linear
\(L_y\) with \(M_y-L_y\in P^{v_D(y)+t}\). Then
\begin{equation}\label{eq:quartic-field-restriction}
 \theta(1+y)=\alpha(\det_E(1+L_y))\,
 \psi_F\bigl(\Tr_{D/F}(\beta y)
        -\Tr_{E/F}(\Gamma\,\tr_E L_y)\bigr).
\end{equation}
In particular \(\theta(1+y)=\psi_F(\Tr_{D/F}(\beta y))\)
already for \(v_D y\ge m\), with \(\psi_F\) trivial on \(\pp_F\).
\end{lemma}
\begin{proof}
In the basis \(1,w,X,wX\) for any uniformizer \(w\) of \(D\),
the four valuations are distinct modulo four. Subtract the
\(1,X\) components of \(X^2\). Its constant component has order
four and its \(X\)-coefficient lies in \(T\OO_F\). The remainder
is nonzero of odd order greater than four. Any nonzero affine
correction at \(X\) has even order, proving maximality and the
assertions for every maximizer.

Put \(Y=f(X)/T\). The basis \((1,X,Y,XY)\) has weights
\((0,2,t,t+2)\). Acting by the quadratic companion on both
pairs gives \(M_X-M_x\in P^{2+t}\), with equality of grades
by evaluation on \(X\). The projection onto the first pair
commutes with \(M_x\) and has nonscalar residue. Conversely if
\([M_X,H]\in P^{3+t}\) for \(H\in\mathfrak A\), then
\([M_{f(X)},H]\in P^{5+t}\). Multiplication by \(f(X)\)
shifts the four graded lines by the odd integer \(4+t\).
Thus all four residues of \(H\) agree, giving
\(H\in\OO_D+P\). Rescaling by \(T^{-l-1}\) proves the formula
for \(k_0\).

For the character formula, such \(L_y\) exist by prescribing
\(M_y\) on an \(E\)-basis adapted to the two grades and extending
\(E\)-linearly. On the \(x\)-multiples the error estimate follows
from \([M_x,M_y]\in P^{2+t+v_D y}\).
Factor
\[
 1+M_y=(1+L_y)\bigl(1+(1+L_y)^{-1}(M_y-L_y)\bigr).
\]
The second factor is ordinary since \(j+t\ge m+1\).
Using the recursive character on the first, the discarded cross
term in the trace has grade at least \(2j+t-2m=1\). This gives
\eqref{eq:quartic-field-restriction}.
At depth \(m\), \(\tr_E L_y\in\pp_E^{l+1}\)
and \(\det_E L_y\in\pp_E^m\) by the two chain weights.
The linear term cancels. The integral element
\(\Gamma\det_E L_y\) has trace in \(\pp_F\), since the residue
trace of a totally ramified quadratic vanishes in residue
characteristic two. This proves the assertion at and above \(m\).
\end{proof}

\begin{corollary}[A quadratic field in the trace formula]
\label{cor:companion}
In Lemma~\ref{lem:quartic-common-restriction}, write
$Y^2=A(X)+B(X)Y$ with $A,B$ affine. Form the $E$-algebra
$J=E[z]$, $z^2=A(x)+B(x)z$, and identify its basis
$1,x,z,xz$ with $1,X,Y,XY$ by $\iota$. Then $J/E$ is a
totally ramified quadratic field. For $b\in\pp_D^j$, writing
$c=\iota^{-1}b$, we have
\[
 \theta(1+b)=\alpha(\Nm_{J/E}(1+c))
 \psi_F\bigl(\Tr_{D/F}(\beta b)
         -\Tr_{E/F}(\Gamma\Tr_{J/E}(c))\bigr).
\]
\end{corollary}
\begin{proof}
Write $t=v_DY$. The four weights modulo four imply
$v_EA(x)=t$ and $2v_EB(x)>t$. The Newton polygon has one
side of half-integral slope. The same weights show that $\iota$
preserves valuation. To multiply basis monomials, first substitute
for $Y^2$ and then reduce powers of $X$ by the companion equation.
In this last operation the only difference is $f(X)=TY$ in
place of $f(x)=0$. It increases the weight of the error by $t$.
Consequently
\[
 v_D\bigl(\iota(cc')-\iota(c)\iota(c')\bigr)
            \ge v_J(c)+v_J(c')+t .
\]
For the companion action $x_0=\iota M_x\iota^{-1}$ this
allows $L_b^0=\iota M_c\iota^{-1}$. For any chosen action $x_1$
in the lemma we have $x_1-x_0\in P^{2+t}$. Let $g$ fix $1,Y$
and send $x_0 v$ to $x_1 v$ for $v=1,Y$. The four weights
give $g\in1+P^t$, and the common quadratic equation gives
$gx_0=x_1g$. Thus $L_b=gL_b^0g^{-1}$ still differs from $M_b$
by an element of $P^{v_D(b)+t}$ for $b\ne0$, and is linear
for the chosen action. Its determinant and trace over $E$ are
unchanged. Equation~\eqref{eq:quartic-field-restriction} now
gives the formula, also trivially for $b=0$.
\end{proof}

\subsection{Recovering the action of Frobenius}
\label{sec:phase}

Here we isolate the part of the comparison that concerns the value
on a prime element. This will allow us to use the same argument for
both characteristics and for the different choices of a minimizing
quadratic test.

Fix $\psi$ trivial on $\pp_F$ and nontrivial on $\OO_F$.
Let $X$ be either an irreducible quartic Weil representation
or a quartic supercuspidal. The letter $Q$ ranges over the irreducible
Weil representations of dimensions one and two. On the linear side
we use their standard correspondents. Put
\[
 b_X(Q)=\Sw(X\otimes Q^\vee),\qquad
 w_X(Q)=\eps(1/2,X\otimes Q^\vee,\psi),
\]
with $\times$ in place of $\otimes$ on the linear side.
\begin{lemma}[The Swan exponent in unramified twists]
With the preceding additive normalization and notation,
\begin{equation}\label{eq:short-power}
 w_{X\otimes\unr_F(z)}(Q)=z^{b_X(Q)}w_X(Q).
\end{equation}
The same formula holds for the corresponding determinant
twist on the linear side. Thus the exponent is the pair
Swan conductor for every irreducible test of dimension
one or two.
\end{lemma}

\begin{proof}
By Lemma~\ref{rev-unequal-ranks} the Artin conductor is
$4\dim Q+b_X(Q)$. Our normalization of $\psi$ subtracts
$4\dim Q$ from this exponent in the unramified twist formula
on both sides, giving \eqref{eq:short-power}.
\end{proof}

\begin{lemma}\label{lem:normalizing-test}
Fix the central character or determinant of $X$ and suppose
$b_X(P)$ is odd for a test $P$. Choose an integer $c$ such that
$cb_X(P)\equiv1\pmod4$. For every test $Q$, the quantities
\begin{equation}\label{eq:short-invariants}
 b_X(Q),\qquad w_X(P)^4,\qquad
 \frac{w_X(Q)}{w_X(P)^{c b_X(Q)}}
\end{equation}
are constant on the orbit of $X$ under unramified twists
preserving that character. If these data agree for $X$ and $X'$ with the same
central character, exactly one unramified twist of $X'$ preserving
that character gives all the individual factors of $X$.
\end{lemma}
\begin{proof}
Such twists have $z^4=1$. Substitution in
\eqref{eq:short-power} gives the constancy, since
$4\mid b_X(Q)(1-cb_X(P))$. Conversely put
$r=w_X(P)/w_{X'}(P)$. Then $r^4=1$. The last equality in
\eqref{eq:short-invariants} says that $w_X(Q)/w_{X'}(Q)$
equals $(r^c)^{b_X(Q)}$ for every $Q$. Thus $z=r^c$ works,
and the equation at $P$ determines it because $b_X(P)$ is odd.
The conductor and the determinant give the identities for all
$s$ and $\psi$ by Lemma~\ref{rev-all-normalizations}.
\end{proof}

In Lemma~\ref{lem:normalizing-test} take $P=1$ for an odd minimum. At an even minimum $2m$ the trivial
test determines $z^2$ because $m$ is odd. What remains is the
sign of $z$. A quadratic test of odd pair conductor determines it.
The computations below produce such a test in both characteristics.
The lemma requires the comparison of the normalized values for
\emph{every} $Q$. A single test determines only the final
unramified twist.

\subsection{Separation by the two ranks of tests}\label{loc:separation}

\begin{lemma}\label{lem:loc-converse}
Two irreducible generic representations of \(\GL_4(F)\) with
equal central characters and equal \(\gamma\)-factors against
all generic tests of ranks one and two are isomorphic.
\end{lemma}
\begin{proof}
Apply the local converse theorem in the form given by Jacquet and Liu
\cite[Conjecture~1.1 and Theorem~1.3]{JL}. For $n=4$ the upper
test rank $\lfloor n/2\rfloor$ is two.
\end{proof}

\begin{proposition}\label{prop:glue-choices}
Suppose each of a collection of constructions at a fixed minimum
preserves the determinant and all the factors, and is invertible
with its auxiliary data fixed. Suppose further that, for two Weil
inputs with the same output, one can choose the same auxiliary
data for both. Then the output is independent of the choices and
the resulting map on the union is injective.
\end{proposition}
\begin{proof}
For fixed Weil input two outputs have the same central character
and the same $\gamma$-factors for the tests of ranks one and two.
Lemmas~\ref{rev-all-normalizations} and~\ref{lem:loc-converse}
therefore identify the outputs.
Given equal outputs for two inputs, calculate both at the common
choice. By the first assertion their outputs are still equal.
The inverse for that choice identifies the inputs.
\end{proof}

\begin{corollary}[Common scalar-minimizing characters]
If the two candidates have the same standard factors
after every scalar twist, their sets of scalar-minimizing
characters coincide. The corresponding assertion for
quadratic tests in the dyadic even case is the later
Corollary~\ref{cor:minball}.
\end{corollary}

\begin{proof}
For each scalar twist, the exponent of $q^{1/2-s}$ in its
standard epsilon factor for $\psi^\circ$ is its Swan conductor
plus four. Thus the two functions being minimized agree.
\end{proof}

\part{The equal-characteristic case}\label{part:equal}

\chapter{Scalar factors and local Fourier transforms}\label{ch:equal-fourier}

The two constructions in characteristic two require different
calculations of scalar factors. For unramified induction we can work
with the inducing data. When inertia acts irreducibly we must
compute the determinant of a local Fourier transform. We relate
this determinant to a local constant and fix the normalization of
Fourier inversion used in the following chapters.

\section{Scalar factors of the unramified constructions in characteristic two}\runningguide{Part \thepart\quad\S\thesection\qquad Scalar factors of the unramified constructions in characteristic two}
\label{sec:char2-scope}
Throughout Part~\ref{part:equal} we work over
$F=k((T))$ of characteristic two, except in statements made
explicitly for a general field. The common notation and the
normalizations of \S\ref{sec:normalizations} remain in force.
The proofs over finite extensions of $\mathbf Q_2$ resume in
\S\ref{sec:munr}.

\subsection{Character twists of algebraically induced types}
\label{sec:character-factors}

For an unramified inducing field the scalar comparison takes two forms.
A period-two type retains a rank-two Godement--Jacquet integral over the
quadratic field. A type induced from a quartic character gives a Tate
factor over the quartic field.

\subsubsection{Godement--Jacquet descent for period-two types}

\begin{proposition}[Period-two character-factor descent]
\label{prop:period-two-gj-descent}
Let $K/F$ be the unramified quadratic extension of a local field
of characteristic two, and put $\psi_K=\psi_F\circ\Tr_{K/F}$.
Let $\Pi_0$ be a twist-minimal supercuspidal representation of
$\GL_2(K)$ of odd Swan conductor $r_0>0$.  Let
$\xi:K^\times\to\C^\times$ be a quasi-character of Swan
conductor $m$, where $r_0<2m$, with ordinary coefficient $T^{-m}t$
and $\bar t\in k_2\setminus k$.  Put
\[
 \Pi=\Pi_0\otimes(\xi\circ\det_K),\qquad
 \pi=\operatorname{ind}^{\mathrm{alg}}_{K/F}\Pi.
\]
For every smooth quasi-character \(\chi\) of \(F^\times\),
\begin{equation}
 \eps_F(s,\pi\otimes\chi,\psi_F)
 =\eps_K(s,\Pi\otimes(\chi\circ N_{K/F}),\psi_K).
 \label{eq:period-two-gj-descent}
\end{equation}
\end{proposition}

\begin{proof}
Put $Q=q^2$.  The trace-compatible additive character $\psi_K$
has conductor $T\OO_K$.  The self-dual measures give
\(\vol(\OO_F)=q^{1/2}\) and
\(\vol(\OO_K)=Q^{1/2}\).
On the \(K\)-basis of the interior quadratic space, set
\[
 \mathfrak A_F=
 \begin{pmatrix}M_2(\OO_F)&M_2(\OO_F)\\
 T M_2(\OO_F)&M_2(\OO_F)\end{pmatrix},
 \qquad
 \mathfrak A_K=
 \begin{pmatrix}\OO_K&\OO_K\\
 T\OO_K&\OO_K\end{pmatrix},
\]
and let \(\frP_F,\frP_K\) be their radicals.
For $M=F,K$, one has \(\frP_M^2=T\mathfrak A_M\) and
\((\frP_M^a)^\perp=\frP_M^{1-a}\).

Let $\beta_0$ be the parameter of $\Pi_0$ of hereditary valuation
$-r_0$, and put $\beta=T^{-m}t+\beta_0$.
Write \(E=K[\beta_0]\), and let \(\xi_E\) be the field
quasi-character of the extended type defining \(\Pi\).  It is the
field quasi-character of \(\Pi_0\) multiplied by \(\xi\circ N_{E/K}\).
In fact $F[\beta]=E$. The residue of $T^m\beta$ is $\bar t$,
so $F[\beta]$ contains the unramified quadratic field $K$. It then
contains $\beta_0=\beta-T^{-m}t$. Thus $E/F$ has degree four and
the finite quotient of the type has multiplicity one in the notation
of \cite[\S5.4]{BH14}.

Let $\zeta\in k_2^\times\subset K^\times$ be the constant lift of
$\bar t$ and write $\beta=T^{-m}\zeta u$. Then
$u=(t/\zeta)(1+T^mt^{-1}\beta_0)\in U_E^1$, since $2m-r_0>0$.
On $U_E^1\subset H_K^1=H_F^1\cap\GL_2(K)$ the two simple
characters agree by the subgroup intersection and interior restriction
in \cite[(2.3.1)--(2.3.2)]{BH14}. The lift of the prescribed
interior character is unique by \cite[(2.3.3)(2)]{BH14}. The interior extended type is a
character because $r_0$ is odd. Thus both types act on $u$ by
$\xi_E(u)$.

Choose the reference extensions of \cite[\S5.6, Lemmas~2 and~3]{BH14}.
Both have value one at $T$. The upper reference extension has
determinant one on $k_2^\times$, and the lower reference character
is trivial there. In multiplicity one the tame factors in
\cite[(3.1.1), (5.7.1)]{BH14} restrict to the same norm-pulled
character on $E^\times$. They give $\xi_E(T)$ at $T$ and
$\xi_E(\zeta)$ at $\zeta$. Consequently the two actions are
\begin{equation}
 \Lambda_F(\beta)=\xi_E(\beta)\,\mathsf S(\bar t),
 \qquad \Lambda_K(\beta)=\xi_E(\beta),
 \label{eq:period-two-field-action}
\end{equation}
where $\mathsf S$ is the determinant-one action implementing conjugation
on the upper Heisenberg space. This normalization characterizes the
action of $k_2^\times$: a scalar character relating two actions has
order dividing both $|k_2^\times|$ and the dimension of the space, a
power of two.

Take compatible matrix coefficients of the rank-two type over $K$
and the quartic type over $F$, each with value one at the identity, and put
\[
 H_M=1+\frP_M^{m+1},\qquad
 \Phi_M(1+X)=\psi_M(-\tr_M(\beta X))
 \quad(X\in\frP_M^{m+1}),
\]
with zero extension outside \(H_M\).
The ordinary character cancels \(\Phi_M\) in the original GJ integral.
Since \(\beta\frP_M^a=\frP_M^{a-2m}\),
\[
 \widehat\Phi_M(Y)=
 \vol(\frP_M^{m+1})\,
 \psi_M(\tr_M Y)\,
 1_{\beta(1+\frP_M^m)}(Y).
\]
Every coset of \(H_M\) in this Fourier support has the same
multiplicative measure as the original integral.
The standard Euler factors of $\Pi$, $\pi$, and their duals are
one: both representations are supercuspidal of rank greater than one.  Thus the GJ ratio here is the epsilon factor itself.
Consequently the remaining calculation is the exact finite operator
sum on \(\frP_M^m/\frP_M^{m+1}\).

For a lift \(Y\) in that quotient, use the normalized operator
\[
 \mathsf D_M(Y)=\psi_M(-\tr_M(\beta Y))\Lambda_M(1+Y).
\]
This is independent of the lift.
Products involving \(\beta_0YY'\) have positive trace valuation,
because \(r_0<2m\).  Thus the cocycle on the semilinear complement
is exactly the trace cocycle from \(T^{-m}t\).
Its centralizer part retains the refinement of \(\xi\).
The mixed centralizer--semilinear cocycles are trivial: the
\(F\)-trace of every quadratic semilinear multiplier is zero.
The operator sum therefore factors over the two summands.

Let \(\mathcal H\) be one irreducible semilinear Heisenberg space,
of dimension \(d_{\mathcal H}\), and let \(\alpha_{\bar t}=\Ad(\bar t)\).
For $\mathsf W=\sum_y\mathsf D(y)^*$ the two products
$\mathsf D(z)\mathsf W$ and $\mathsf W\mathsf D(\alpha_{\bar t}^{-1}z)$ have the same coefficient
at $\mathsf D(x)$. In the first product its phase is
$\Psi(\tr(\bar t(x^2+xz)))$; in the second it is
$\Psi(\tr(\bar t(x^2+\alpha_{\bar t}^{-1}(z)x)))$.
The products are taken in the graded algebra, with the factor $T^m$ removed in degree $2m$. Cyclicity of trace and $\alpha_{\bar t}^{-1}(z)=\bar t^{-1}z\bar t$ give
\[
 \mathsf D(z)\mathsf W
   =\mathsf W\mathsf D(\alpha_{\bar t}^{-1}z).
\]
Hence Schur's lemma and the trace of the Weyl operators give
\begin{equation}
 \mathsf W\mathsf S(\bar t)^{-1}
   =\frac{d_{\mathcal H}}{\tr\mathsf S(\bar t)}\,I.
 \label{eq:period-two-finite-intertwiner}
\end{equation}

If \(m=2a\), the residue quotient has two diagonal \(M_2(k)\)
blocks.  Their semilinear complements are two Heisenberg planes,
each of dimension \(q\).
The nontrivial norm-one residue torus has trace \(-1\) on each.
Its conjugation action on the full matrix algebra
gives \(|\tr\mathsf S(c)|^2=1\) for \(c\ne1\).
Lemma~\ref{rev-omitted-weight} and the determinant-one normalization give each nontrivial character once.
Using the field action \eqref{eq:period-two-field-action}, the two factors in \eqref{eq:period-two-finite-intertwiner} are
\(-q\), and their product is \(q^2\).

On the two centralizer lines put
\[
 R_\xi(x)=
 \xi(1+T^a\widetilde x)\,
 \psi_K(-T^{-a}t\widetilde x),\qquad
 g_\xi=Q^{-1/2}\sum_{x\in k_2}R_\xi(x).
\]
The lifts use the ordinary trace normalization defining
$\mathsf D_M(Y)$.
The centralizer sum is \(q^2\overline{g_\xi}^{\,2}\).
The quartic sum is therefore \(q^4\overline{g_\xi}^{\,2}\).

If \(m=2a+1\), the quotient consists of an upper block \(T^aX\)
and a lower block \(T^{a+1}Z\).
The centralizer sum is
\(\sum_{x,z\in k_2}\Psi_K(\bar t xz)=q^2\).
The semilinear space has the Schr\"odinger model on functions on \(k_2\).
Its residue torus acts by the permutation
\(x\mapsto(\bar t/\bar t^\sigma)x\), of trace one.
Equation \eqref{eq:period-two-finite-intertwiner} gives the
semilinear scalar \(q^2\), and hence the quartic sum is \(q^4\).
Both cases have kept \(\mathsf S(\bar t)\) until the contraction.

The additive volumes and determinant sizes are
\[
 \vol(\frP_F^{m+1})=q^{-8m-4},
 \quad
 \vol(\frP_K^{m+1})=q^{-4m-2},
 \quad
 |\det_F\beta|_F=|\det_K\beta|_K=q^{4m}.
\]
In the dual GJ integral the determinant weights have exponents
\(5/2-s\) over \(F\) and \(3/2-s\) over \(K\).  Therefore
\[
 q^{-8m-4}q^{4m(5/2-s)}q^4
 =q^{-4m-2}q^{4m(3/2-s)}q^2
 =q^{-4m(s-1/2)}.
\]
The remaining factors are the identical scalar
\(\xi_E(\beta)^{-1}\), the identical trace value
\(\psi_F(\tr_F\beta)
 =\psi_K(\tr_K\beta)\), and
\(\overline{g_\xi}^{\,2}\) when \(m\) is even.
This proves \eqref{eq:period-two-gj-descent} for the untwisted pair.

If \(\Sw(\chi)\le m\), replace \(\xi\) by
\(\xi(\chi\circ N_{K/F})\).
At equal Swan its leading residue changes from \(\bar t\) to
\(\bar t+c\), \(c\in k\), which remains outside \(k\).
More explicitly, let \(b_\chi\) be an ordinary coefficient
of \(\chi\) on \(U_F^{\lfloor m/2\rfloor+1}\), with
\(v_F(b_\chi)\ge-m\), and set
\(\xi'=\xi(\chi\circ N_{K/F})\), \(\beta'=\beta+b_\chi\).
On the common ordinary subgroup the determinant twist adds
\(b_\chi\) to the trace coefficient. On \(E^\times\) it
multiplies both labels by \(\chi\circ N_{E/F}\).
The semilinear contraction is again \(q^2\), since
\(\overline{t+T^m b_\chi}\notin k\). For even \(m\) the
centralizer sum is now \(q^2\overline{g_{\xi'}}^{\,2}\)
on both sides. This phase can change. Both determinant sizes
are still \(q^{4m}\), and the trace values agree by transitivity
of trace. Thus the two integrals have the same new factors.

Finally suppose \(n=\Sw(\chi)>m\).
Choose its ordinary coefficient \(c\in F\) of valuation \(-n\)
and replace \(\beta\) by \(\beta_\chi=\beta+cI\).
The original representations are ordinary on \(1+\frP_M^n\);
their quadratic product errors have positive trace valuation.
The residue of the unit part of \(\beta_\chi\) is scalar.
Thus its outer operator is the identity, and its scalar label
is the same on the two sides.

For odd \(n\), the finite sums are
\(\sum_{X,Z\in M_2(k)}\Psi(\bar c\tr(XZ))=q^4\)
and \(\sum_{x,z\in k_2}\Psi_K(\bar c xz)=q^2\).
Here and below \(\bar c\) means the residue of \(T^nc\).
For \(n=2a\), let \(R_\chi\) be its middle refinement and
\(g_\chi=q^{-1/2}\sum_{u\in k}R_\chi(u)\).
For each diagonal \(M_2(k)\) block, the determinant expansion gives
\[
 \sum_{X\in M_2(k)}
 R_\chi(\tr X)^{-1}
 \Psi(\bar c\det X)=q^2\overline{g_\chi}^{\,2}.
\]
Indeed the off-diagonal sum is \(q\), and the identity
\(R_\chi(u+v)=R_\chi(u)R_\chi(v)\Psi(\bar c uv)\)
separates the two diagonal variables.
The quartic sum is \(q^4\overline{g_\chi}^{\,4}\).

The norm-pullback refinement satisfies
\begin{equation}
 R_{\chi\circ N}(z)
   =R_\chi(\Tr z)\Psi(\bar c Nz),
 \qquad
 g_{\chi\circ N}=-g_\chi^2.
 \label{eq:period-two-norm-gauss}
\end{equation}
Proposition~\ref{prop:middle-norm-gauss}, with $v_0=\bar c$,
gives the second identity from the first and retains the complete
quadratic refinement.
The sum for the rank-two representation over $K$ is consequently
\(q^2\overline{g_{\chi\circ N}}^{\,2}
 =q^2\overline{g_\chi}^{\,4}\).
The volume and determinant weights again contribute the common factor
$q^{-4n(s-1/2)}$, giving exact equality.
This completes the proof for all \(\chi\) and all \(s\).
\end{proof}

\begin{corollary}[Scalar comparison for period-two quartic candidates]
The Godement--Jacquet descent
\eqref{eq:period-two-gj-descent}, together with the
rank-two correspondence, gives the scalar comparison
for the period-two quartic candidate, for every
nontrivial additive character.
\end{corollary}

\begin{proof}
Since the unramified quadratic induction constant is raised to the
even power two, the arithmetic induction formula has no additional
scalar here.  The established rank-two correspondence therefore turns
\eqref{eq:period-two-gj-descent} into the required rank-one
comparison for the period-two quartic candidate.
Changing the additive character uses the already exact central
character and determinant identities.
\end{proof}

\subsubsection{Character factors of unramified quartic types}

Using the maximal order rather than the companion lattice removes the
restriction on the Swan conductor of the quasi-character remaining after
removal of the norm pullback from the unramified quadratic extension.  Equation~\eqref{eq:period-two-finite-intertwiner} depends only on the
finite symplectic quotient and its character.  Passing to the maximal
order adds one hyperbolic summand to that quotient; its Weil
normalization is included explicitly in Proposition~\ref{prop:unramified-quartic-character-comparison}.

\begin{proposition}
\label{prop:unramified-quartic-character-comparison}
Let \(L/F\) be unramified of degree four, and let \(\Gamma\) be a regular quasi-character of \(L^\times\). Let \(\pi_\Gamma\) be the supercuspidal representation compactly induced from the maximal simple type attached to \((L,\Gamma)\), normalized by
\(\pi_\Gamma(TI_4)=-\Gamma(T)I\) and determinant-one upper
Heisenberg extension.  Then, for every quasi-character \(\chi\) of
\(F^\times\),
\begin{equation*}
 \eps(s,\pi_\Gamma\otimes(\chi\circ\det),\psi_F)
 =
 \eps\!\left(s,\Ind_{W_L}^{W_F}
       \bigl(\Gamma(\chi\circ N_{L/F})\bigr),\psi_F\right).
\end{equation*}
Both sides have trivial Euler factors, so the same equality
holds for gamma factors.
\end{proposition}

\begin{proof}
First suppose $\Gamma$ and $\chi$ are trivial on principal
units. Let $k_4$ be the residue field of $L$ and set
$\alpha=\overline\Gamma(\overline\chi\circ N_{k_4/k})$. This is
regular because the norm twist is Frobenius invariant.
The depth-zero extended type restricts on $\GL_4(\OO_F)$
to the inflation of the Green cuspidal $\sigma_\alpha$
\cite[\S3.5]{BH14}.

We use the Godement--Jacquet test $1_{1+TM_4(\OO_F)}$ and a
matrix coefficient of this type of value one at the identity,
supported on $F^\times\GL_4(\OO_F)$ by compact induction.
Its test-function Fourier transform is
$q^{-8}\psi_F(\tr Y)1_{M_4(\OO_F)}(Y)$.
The dual integral on $T^j\GL_4(\OO_F)$ vanishes for $j>0$:
the additive character there is trivial and compact averaging projects
onto the invariant space of $\sigma_\alpha^\vee$, which is zero.
Only $j=0$ remains. Dividing by the original multiplicative volume,
the central matrix Gauss sum acts by the scalar
\[
 q^{-8}\sum_{g\in\GL_4(k)}\Psi(\tr g)\,
                   \sigma_\alpha(g^{-1})
 =-q^{-2}\sum_{z\in k_4^\times}\alpha(z)^{-1}
                    \Psi(\Tr_{k_4/k}z)\,I .
\]
Apply Kondo's theorem to the contragredient Green cuspidal,
whose character parameter is $\alpha^{-1}$. Its single regular
orbit has degree four and multiplicity one, so the coefficient is
$(-1)^{4-1}q^{4(4-1)/2}=-q^6$ before the Fourier volume is included
\cite[Theorem, p.~245, proved in \S2.2]{Kondo63}. The right-hand
side is the Tate epsilon factor over $L$ multiplied by the unramified
induction constant $(-1)^3$. The surviving shell has unit determinant in absolute value, so the epsilon-factor equality holds for every $s$ and every unramified part of the two characters.

For positive Swan conductor, use the following rank-$r$ normalization.

For rank \(r\) over a field \(H\) with residue cardinality \(q_H\), put
\(\vol(\OO_{H})=q_H^{1/2}\).
Let \(\varrho_H\) denote the representation under consideration, and let \(\beta=T^{-n}A\), where \(A\) is an integral invertible matrix. Set \(\mathsf K_i=1+T^iM_r(\OO_H)\) for \(i\ge1\).
Here we use representations with trivial standard Euler factors
on both sides. Write \(V_\beta\) for the space on which
\(1+X\in\mathsf K_{\lfloor n/2\rfloor+1}\) acts by
\(\psi_H(\tr(\beta X))\). Both \(\beta\) and
\(\mathsf K_{\lceil n/2\rceil}\) preserve this space. Indeed
\(\beta\) normalizes the lattice and commutes with its own
coefficient, and for the second assertion the commutator error
in the trace has valuation at least
\(\lceil n/2\rceil+\lfloor n/2\rfloor+1-n=1\).
Take \(v\in V_\beta\) and any linear form \(\ell_v\) there with
\(\ell_v(v)=1\). Composing with the compact character projector
extends it to a smooth dual vector. For \(n=2a-1\), take the GJ test
\[
 \Phi(1+X)=\psi_{H}(-\tr(\beta X)),
 \qquad X\in T^aM_r(\OO_{H}),
\]
and zero elsewhere.  Its Fourier transform is exactly
\[
 \widehat\Phi(Y)=
 q_H^{r^2(1/2-a)}\psi_{H}(\tr Y)
 1_{\beta+T^{1-a}M_r(\OO_{H})}(Y)
 =
 q_H^{r^2(1/2-a)}\psi_{H}(\tr Y)
 1_{\beta \mathsf K_a}(Y).
\]
If the \(\beta\)-action is scalar \(c_\beta\),
the ordinary character cancels in the inverse matrix coefficient.
The multiplicative Haar volume cancels as well.  The GJ functional
equation \cite{GJ}, with determinant exponent
\(s+(r-1)/2\), gives
\begin{equation}
 \eps(s,\varrho_H,\psi_{H})
 =
 c_\beta^{-1}\psi_{H}(\tr\beta)
 q_H^{-rn(s-1/2)}.
 \label{eq:maximal-order-odd-gj}
\end{equation}

For \(n=2a\), use the same test on \(\mathsf K_{a+1}\).  Its Fourier
support is \(\beta \mathsf K_a\).  With residue lifts in the coefficient
field, define
\[
 \mathsf D(Y)=\varrho_H(1+T^aY)
       \psi_{H}(-T^a\tr(\beta Y)).
\]
The exact formula is
\begin{equation}
 \eps(s,\varrho_H,\psi_{H})
 =
 q_H^{-r^2/2}q_H^{-rn(s-1/2)}
 \psi_{H}(\tr\beta)
 \ell_v\!\left(
      \left[\sum_{Y\in M_r(k_{H})}\mathsf D(Y)^*\right]
      \varrho_H(\beta)^{-1}v\right).
 \label{eq:maximal-order-even-gj}
\end{equation}
Indeed the additive volume is \(q_H^{-r^2a-r^2/2}\), while
\(|\det\beta|=q_H^{rn}\).  Partitioning \(\mathsf K_a\) into
\(\mathsf K_{a+1}\)-cosets gives the unnormalized sum displayed here.
Here the star denotes inverse, equivalently adjoint for a
\(\mathsf K_a\)-invariant Hermitian form. In the dual coefficient
at \(\beta(1+T^aY)\) the inverse of \(\beta\) acts first.
For arbitrary \(v,\ell_v\) the same test multiplies the left
side of \eqref{eq:maximal-order-even-gj} by \(\ell_v(v)\),
including when this is zero. Thus the sum followed on its right by
\(\varrho_H(\beta)^{-1}\), with the displayed scalar factors,
equals the epsilon factor times the identity on all of \(V_\beta\).
This also applies to the parabolic reference below whenever
its inducing factors have trivial standard Euler factors and duals.

Choose a scalar translate of \(\Gamma\) with least Swan
conductor \(m\). If \(m=0\), use the tame calculation above and
the positive scalar twists below. For \(m>0\) the leading residue
has degree two or four over \(k\). Indeed, a rational leading
residue could be cancelled by a character on \(U_F^m/U_F^{m+1}\)
pulled back by the norm, whose action on this grade is the
residue trace.
The type twist is
\[
 \pi_{\Gamma(\chi\circ N_{L/F})}
       =\pi_\Gamma\otimes(\chi\circ\det),
\]
including the uniformizer value. We justify this use of the
compact construction, since the translate can change the depth.
Let \(P\subset L\) be the parameter field of the simple
character in the construction with interior field \(L\).
It is unramified, possibly \(F\) or the quadratic subfield.
For the part of \(\chi\) trivial on principal units,
use \(\phi=\chi\circ N_{P/F}\) in
\cite[(3.1.1), (5.8.3)]{BH14}. Its flat character on the
upper group is \(\chi\circ\det_F\) by restriction to the
\(P\)-centralizer, and its interior character is
\(\chi\circ N_{L/F}\).

For the remaining part take \(\chi(T)=1\) and
\(\chi|_{k^\times}=1\). Lemma~\ref{lem:actual-shift}
gives the twisted simple character on the same groups and
restricts it to the norm twist over \(L\). For a scalar
parameter, including the trivial character at depth zero,
this is simply the determinant character on the principal
congruence group, with the two scalar characters multiplied
before choosing the parameter. Tensor the paired reference
extensions by these determinant characters. Intertwining is
preserved by ambient twisting, and the commutator pairing is
unchanged. The characters kill \(T\) and the residue torus.
In \cite[(5.6.1)]{BH14} both traces acquire the same factor
\(\chi(N_{L/F}x)\) at each permitted interior \(x\), since
the extra root of unity has determinant of odd order.
Thus the uniqueness in \cite[\S5.6, Lemma~3]{BH14} pairs
the twisted extensions, and (5.7.1) attaches the same finite
label, also for a tame lower character over the quadratic
subfield. Finally the correction \(\nu_4^{-1}\) is fixed and
the action at \(T I_4\) gains \(\chi(T^4)\) for the full twist.
This proves the identity by compact induction.

First suppose its leading residue is \(t\in k_2\setminus k\).
Write
\(\Gamma=\lambda(\xi\circ N_{L/K})\), where
\(\Sw\lambda=h_0<m=\Sw\xi\).
Take \(\lambda\) of least possible Swan conductor in this
decomposition by absorbing norm characters in \(\xi\).
The regularity of \(\Gamma\) implies regularity of \(\lambda\)
over \(K\). Write \(\beta=\beta_\xi+\beta_\lambda\) for the
sum of the two ordinary coefficients, taking the latter zero
for tame \(\lambda\). On the common upper-half group this is
the coefficient of \(\Gamma\) by norm expansion.
Let \(\Pi_\lambda\) be the rank-two representation over
\(K\) attached to \(\Ind_{W_L}^{W_K}\lambda\), and put
\(\Pi_K=\Pi_\lambda\otimes(\xi\circ\det_K)\).
The normalized unit part of \(\beta\) has residue in \(k_2^\times\),
central on the lower type.  Its principal-unit action is the \(\Gamma\)-value.  Both the quartic type and \(\Pi_K\) give the
uniformizer the value \(-\Gamma(T)\).
Thus their \(\beta\)-scalars coincide at odd \(m\).
Equation~\eqref{eq:maximal-order-odd-gj} gives identical answers:
their common spectral power is \(q^{-4m(s-1/2)}\).

Let \(m=2a\).  The lower type is ordinary at depth \(a\), since
\(h_0<2a\).  Decompose
\[
 M_4(k)=M_2(k_2)\oplus M_2(k_2)\sigma.
\]
On its centralizer the normalized action is
\[
 \mathsf D(C)=R_\xi(\tr_{k_2}C)
       \Psi_K(t\det_{k_2}C),\qquad
 g_\xi=q^{-1}\sum_{z\in k_2}R_\xi(z).
\]
Here \(R_\xi\) uses the same ordinary denominator as \(\beta\).
Summing the two off-diagonal entries of \(C\) gives \(q^2\);
the identity
\(R_\xi(x+y)\Psi_K(txy)=R_\xi(x)R_\xi(y)\)
therefore gives
\[
                         \sum_C\mathsf D(C)=q^4g_\xi^2.
\]
The semilinear Heisenberg representation is the tensor product of
two diagonal \(q\)-dimensional planes and an off-diagonal hyperbolic
factor.  Each diagonal torus trace is \(-1\), by the
determinant-one torus calculation used in
\eqref{eq:period-two-finite-intertwiner}.

On the hyperbolic factor the normalized torus action is the permutation
of its \(k_2\) Schr\"odinger coordinate.  It has trace one and
determinant one.  Consequently its torus trace is one and
\eqref{eq:period-two-finite-intertwiner} gives
\[
 \left[\sum_{Y\in M_4(k)}\mathsf D(Y)^*\right]\mathsf S(t)^{-1}
                    =q^8\overline{g_\xi}^{\,2}I.
\]
The cross cocycles are trivial, since a quadratic semilinear
multiplier has zero \(F\)-trace.
The quartic \(\beta\)-action is \(\Gamma(\beta)\mathsf S(t)\);
the \(K\)-rank-two action is scalar \(\Gamma(\beta)\).
Thus the quartic sum with normalizer \(q^{-8}\) and the
rank-two sum with normalizer \(q^{-4}\) both give
\(\overline{g_\xi}^{\,2}\). Hence in both parities
\begin{equation*}
       \eps(s,\pi_\Gamma,\psi_F)
                    =\eps(s,\Pi_K,\psi_K).
\end{equation*}
The rank-two correspondence \cite{BHGL2} identifies the right side with the
factor of \(\Ind_{W_L}^{W_K}\Gamma\).
The \(K/F\) induction constant is squared in dimension two, hence
is one.  This proves the desired comparison.

If the lower type is regular tame, impose the determinant-one normalization on the upper Heisenberg extension before tensoring the lower finite cuspidal representation.  The residue units of \(L\) act through this tensor product.

Now let the leading residue \(t\) have degree four.  At odd \(m\),
the scalar is
\(\nu_4(\beta)\Gamma(\beta)=-\Gamma(\beta)\).
Equation~\eqref{eq:maximal-order-odd-gj} is therefore minus the
rank-one Tate expression over \(L\).
At even \(m=2a\), the noncentral residue space is
\[
 (k_4\sigma\oplus k_4\sigma^3)\oplus k_4\sigma^2.
\]
The first summand is hyperbolic, with determinant-one permutation
action of trace one.  The second is a Heisenberg plane over \(k_2\)
of representation dimension \(q^2\); its norm-one torus element
\(t/t^{q^2}\) is nontrivial, so its determinant-one trace is \(-1\).
The upper Heisenberg space has dimension \(q^6\), and
\eqref{eq:period-two-finite-intertwiner} therefore gives the scalar
\(-q^6\).  The adjoint centralizer sum is
\(q^2\overline{g_\Gamma}\), where
\[
 g_\Gamma=q^{-2}\sum_{z\in k_4}
       \Gamma(1+T^az)\psi_L(-T^a\beta z).
\]
Hence
\[
 \left[\sum_{Y\in M_4(k)}\mathsf D(Y)^*\right]\mathsf S(t)^{-1}
                     =-q^8\overline{g_\Gamma}I.
\]
Formula~\eqref{eq:maximal-order-even-gj} is again minus the
rank-one Tate expression over \(L\).  In both parities this sign
is precisely \(\lambda_{L/F}(\psi_F)=-1\).

It remains to allow an arbitrary scalar twist.
For \(\Sw\chi\le m\), the leading residue is changed
by an element of \(k\); its degree is unchanged and it cannot
vanish.  Equations~\eqref{eq:maximal-order-odd-gj} and~\eqref{eq:maximal-order-even-gj} remain valid with the changed refinement, since the residue degree is unchanged. In the quadratic case \(\lambda\) may be kept fixed.

If \({h_\chi}=\Sw\chi>m\), let \(b_\chi\in F\) be its
ordinary coefficient and put \(\beta_\chi=\beta+b_\chi\).
Its normalized residue belongs to \(k^\times\).  Its action
is therefore the scalar
\[
 \nu_4(\beta_\chi)\Gamma(\beta_\chi)
                         \chi(N_{L/F}\beta_\chi).
\]
For odd \({h_\chi}\), the original type is ordinary at \(({h_\chi}+1)/2\), and
\eqref{eq:maximal-order-odd-gj} proves the comparison immediately.
For \({h_\chi}=2a\), it is already ordinary on \(\mathsf K_a\).
After its linear action is canceled, the normalized operator is
\[
 \mathsf D_\chi(Y)=R_\chi(\tr Y)
             \Psi(c_\chi\,e_2(Y)),
 \qquad c_\chi=\overline{T^{2a}b_\chi}\ne0.
\]
Terms of degree at least three in the determinant expansion
have valuation at least \(3a\ge 2a+1\) and are killed by
\(\chi\).  Summing each off-diagonal pair and then the diagonal gives
\[
 \sum_{Y\in M_r(k)}\mathsf D_\chi(Y)
   =q^{r(r-1)/2}
       \left(\sum_{z\in k}R_\chi(z)\right)^r
   =q^{r^2/2}g_\chi^r.
\]
The normalized quartic GJ factor is
\(\overline{g_\chi}^{\,4}\).
On the \(L\)-side the old \(\Gamma\)-action is ordinary and
cancels too.  Applying the quadratic norm-refinement identity
\eqref{eq:period-two-norm-gauss} twice gives
\[
                  g_{\chi\circ N_{L/F}}=-g_\chi^4.
\]
Together with \(\lambda_{L/F}(\psi_F)=-1\), this is the required
comparison with its phase.
For a positive-Swan twist of a depth-zero representation, the finite type
is trivial on \(\mathsf K_1\), so the displayed operator sum and the two
applications of \eqref{eq:period-two-norm-gauss} are unchanged.

Additive covariance and equality
of the determinants, including the value at \(T\), extend the
result from the chosen conductor convention to every nontrivial
additive character.
\end{proof}

\subsubsection{Quadratic epsilon factors at minimal depth}

\begin{proposition}[Minimal quadratic types and tame twists]
\label{prop:minimal-quadratic-tame-twist}

Let $K/F$ be unramified quadratic in characteristic two, with
$|k|=q$, and use the fixed character $\psi_F$ and
$\psi_K=\psi_F\circ\Tr_{K/F}$.
Choose $a\in k_2^\times\setminus k$ in the coefficient field and put
\[
 \beta=\begin{pmatrix}1&T^{-1}a\\1&0\end{pmatrix},\qquad E=K[\beta].
\]
Let $\Pi_0$ be the rank-two representation of the minimal type $(J_K,\Lambda_K)$ with coefficient $\beta$, and let
$\pi=\operatorname{ind}^{\mathrm{alg}}_{K/F}\Pi_0$ use the canonical extension.  For every quasi-character $\chi:F^\times\to\C^\times$
trivial on $U_F^1$, one has
\begin{equation*}
 \begin{split}
 \eps_F(s,\pi\otimes\chi,\psi_F)
 &=\eps_K(s,\Pi_0\otimes(\chi\circ N_{K/F}),\psi_K)\\
 &=\Lambda_K(\beta)^{-1}
   \chi(N_{K/F}(T^{-1}a))^{-1}q^{\,1-2s}.
 \end{split}
\end{equation*}
\end{proposition}

\begin{proof}
The relation $\beta^2+\beta=T^{-1}a$ shows that $E/K$ is
totally ramified quadratic and $E=F[\beta]$.
In the multiplication embedding of $K$, the hereditary orders are
\[
 \mathfrak A_F=
 \begin{pmatrix}M_2(\OO_F)&M_2(\OO_F)\\
 TM_2(\OO_F)&M_2(\OO_F)\end{pmatrix},\qquad
 \frP_F=
 \begin{pmatrix}TM_2(\OO_F)&M_2(\OO_F)\\
 TM_2(\OO_F)&TM_2(\OO_F)\end{pmatrix}.
\]
Their intersections with $M_2(K)$ are respectively
\[
 \mathfrak A_K=
 \begin{pmatrix}\OO_K&\OO_K\\T\OO_K&\OO_K\end{pmatrix},
 \qquad
 \frP_K=
 \begin{pmatrix}T\OO_K&\OO_K\\T\OO_K&T\OO_K\end{pmatrix}.
\]
For $H=F,K$, write $U_H=1+\frP_H$ and
$\theta_H(1+X)=\psi_H(\tr_H(\beta X))$.
These are characters since
$\tr_H(\beta\frP_H^2)\subset T\OO_H$.
At this minimal level $H^1=J^1=U_H$, and
\[
 J_H=E^\times U_H,\qquad
 \Lambda_F(eu)=\Lambda_K(e)\theta_F(u).
\]
This formula is well defined by trace compatibility on
$E^\times\cap U_H=U_E^1$.
It is the canonical induction extension: there is no middle
Heisenberg quotient, its normalized odd residue extension agrees,
and the complete type value $\Lambda_F(\beta)=\Lambda_K(\beta)$ is retained.

We use the Godement--Jacquet equation \cite{GJ} with self-dual
additive measure and Fourier kernel $\psi_H(\tr_H(XY))$.
Put $\Phi_H=\theta_H^{-1}\mathbf1_{U_H}$.
The normalized coefficient $f_H$ of the type-supported vector is
$\Lambda_H$ on $J_H$ and zero elsewhere.
For $\chi_F=\chi$ and $\chi_K=\chi\circ N_{K/F}$, the original
zeta integral, with weight $|\det g|_H^{s+(n_H-1)/2}$, is
$\vol(U_H)$, where $n_F=4$ and $n_K=2$.
Direct Fourier integration gives
\[
 \widehat\Phi_H(Y)=
 \vol_{\rm add}(\frP_H)
 \psi_H(\tr_H Y)\,
 \mathbf1_{\beta+\frP_H^\perp}(Y).
\]
Entrywise trace duality and the lattice-chain shift by $\beta$ give
\[
 \frP_H^\perp=\mathfrak A_H,\qquad
 \beta+\mathfrak A_H=\beta(1+\frP_H).
\]
On this single coset $Y=\beta u$, the Fourier character is
$\psi_H(\tr_H\beta)\theta_H(u)$.
The dual coefficient cancels $\theta_H(u)$ exactly.
Moreover $\tr_K\beta=1$ and $\psi_K(1)=1$.
The ratio of dual to original integrals is therefore
\[
 \vol_{\rm add}(\frP_H)
 \Lambda_H(\beta)^{-1}\chi_H(\det_H\beta)^{-1}
 |\det_H\beta|_H^{(n_H+1)/2-s}.
\]
Self-duality gives
$\vol_{\rm add}(\frP_F)=q^{-4}$ and
$\vol_{\rm add}(\frP_K)=q^{-2}$.
Also $\det_K\beta=T^{-1}a$, $\det_F\beta=N_{K/F}(T^{-1}a)$,
and both determinant absolute values are $q^2$.  Thus
\[
 q^{-4}(q^2)^{5/2-s}=q^{-2}(q^2)^{3/2-s}=q^{1-2s}.
\]
The type and determinant-character factors agree as well.
The standard Euler factors are one, so the functional equation
proves the asserted equality of epsilon factors.
\end{proof}

\section{Local Fourier determinants and local constants}\label{sec:unified-local-bridge}\runningguide{Part \thepart\quad\S\thesection\qquad Local Fourier determinants and local constants}
Let $F=k((t))$, where $k$ is a finite field of characteristic $p>0$ and cardinality $q$. Fix a nontrivial character $\psi_0:\F_p\to\C^\times$ and put $\Psi=\psi_0\circ\Tr_{k/\F_p}$. Choose a prime $\ell\ne p$ and identify $\overline\Q_\ell$ with $\C$.

For a finite extension $L=k_L((v))$ of $F$ and a meromorphic differential $\omega$ on $L$, define
\[
 \psi_\omega(x)=
 \psi_0\!\left(\Tr_{k_L/\F_p}\Res_v(x\omega)\right),
 \qquad x\in L.
\]

We let deck transformations act by permutation of the basis of
geometric points in the direct image. For the Artin--Schreier
cover \(X=Z^p-Z\), take \(\AS_\Psi\) to be the
\(\psi_0^{-1}\)-eigensheaf. Its geometric Frobenius trace at
\(x\in k_d\) is \(\Psi(\Tr_{k_d/k}x)\), since geometric Frobenius
translates the fibre by \(-\Tr_{k_d/\mathbf F_p}x\).
For a regular function \(g\) write \(\AS_\Psi(g)\) for its
pullback along \(g\). All Frobenius traces below use geometric Frobenius. Swan conductors at $0$ or $\infty$ are those of the corresponding local inertia representations on geometric generic stalks.

In the following proof a Weil representation has finite inertia image; general quasi-unipotent germs are treated by the multiplicative extension explained in \S\ref{loc:punctures}.

Let $\mathcal F_\Psi^{(0,\infty)}$ denote Laumon's local Fourier transform from $0$ to $\infty$, in the normalization of~\cite[Section~2.4]{Laumon}, with kernel $\AS_\Psi(t/z)$. For a Weil representation $(\sigma,V)$ of $W_F$, define
\begin{equation}\label{eq:unified-two-functionals}
\begin{aligned}
D_F^t(\sigma)&=\det\mathcal F_\Psi^{(0,\infty)}(\sigma)(z),\\
\Phi_F^t(\sigma)&=(-1)^{\dim V+\Sw_F(\sigma)}D_F^t(\sigma),\\
\mathcal E_F^t(\sigma)&=q^{a_F(\sigma)/2}\Delta_F(\sigma,\psi_{dt})
 \det(-\Fr_k\mid V^{I_F}).
\end{aligned}
\end{equation}
Here $D_F^t(\sigma)$ is the value on the target uniformizer $z$ of the determinant character of the local Fourier transform. No additional half-Tate normalization is included in $D_F^t$. For a finite extension $E=k_E((u))$ of $F$, define $D_E^u$, $\Phi_E^u$ and $\mathcal E_E^u$ by the same formulas over $E$.

\begin{lemma}[Multiplicativity of Fourier invariants]\label{lem:Fourier-invariant-multiplicativity}
The three expressions in~\eqref{eq:unified-two-functionals} are multiplicative on exact sequences and therefore extend multiplicatively to virtual Weil representations.
\end{lemma}
\begin{proof}
The exactness and rank formula for local Fourier transformation are~\cite[Theorem~2.4.3(i)]{Laumon}. They give the assertion for $D_F^t$ and $\Phi_F^t$. Inertia has finite image, so its invariant functor is exact over the characteristic-zero coefficient field. Together with multiplicativity of epsilon factors, this gives the assertion for $\mathcal E_F^t$.
\end{proof}

\subsection{Rank-one Fourier determinants}\label{subsec:rank-one-Fourier-determinants}
Let $\chi:F^\times\to\C^\times$ be a quasi-character. Write $W_{n_{\mathrm W}}$ for the length-$n_{\mathrm W}$ $p$-typical Witt-vector functor. Choose a polar Witt representative
\[
 \boldsymbol a(X)=(a_0(X),\ldots,a_{n_{\mathrm W}-1}(X))\in W_{n_{\mathrm W}}(k[X])
\]
of the wild part of $\chi$, with each $a_i(X)$ a finite sum of monomials $cX^j$ with $j>0$ and $p\nmid j$, such that the Artin--Schreier--Witt character of $\boldsymbol a(t^{-1})$ agrees with $\chi$ on $U_F^1$ and is trivial on $t^\Z k^\times$. We explain the polar reduction using the Artin--Schreier--Witt
sequence and the residue pairing of
\cite[Equations~(2.5.1)--(2.5.3) and~(8.11.3)]{AbbesSaito10}.
More precisely, if \(F_{\rm W}\xi-\xi=z\) in length \(m+1\)
and \(g_u\) denotes geometric reciprocity, the convention is
\[
 g_u\xi-\xi=-\Tr_{W(k)/\mathbf Z_p}
 \Res_t\left(\sum_{j=0}^m p^j
 \widetilde z_j^{\,p^{m-j}}\,d\log\widetilde u\right)
 \pmod{p^{m+1}},
\]
with lifts in the \(p\)-adic completion of \(W(k)((t))\).
Reversing reciprocity reverses this sign.

Extend the restriction of \(\chi\) to \(U_F^1\) trivially
across \(t^\Z k^\times\). It has finite \(p\)-power order,
so in sufficiently large positive length the sequence above
represents it by a Witt vector over \(F\), using the character
of the cyclic kernel specified below. Reduce the coordinates
in order, starting at zero. Adding a Witt coboundary supported
from coordinate \(i\) onward changes that coordinate by
\(b^p-b\) and fixes the earlier ones. This map is bijective
on \(t k[[t]]\), and perfection of \(k\) permits replacing
each pole of order divisible by \(p\) by one of order divided
by \(p\). At this stage the remaining constant \(c_i\) has
trace zero. Indeed apply the displayed pairing at \(u=t\)
in length \(i+1\). The truncated character still kills \(t\),
and the previously reduced coordinates have no constant term
even after lifting and taking powers. Thus only
\(p^i\Tr_{k/\F_p}(c_i)\) remains modulo \(p^{i+1}\).
Remove \(c_i\) by a constant coboundary and continue.
No condition on the later coordinates is needed at this step.

Let $\mathcal L_{\boldsymbol a}$ be the rank-one eigensheaf of the Artin--Schreier--Witt cover
\[
 \Fr(\boldsymbol Z)-\boldsymbol Z=\boldsymbol a(X)
\]
for the character $W_{n_{\mathrm W}}(\F_p)\simeq\Z/p^{n_{\mathrm W}}\Z\to\C^\times$ sending $1$ to $\exp(2\pi i/p^{n_{\mathrm W}})$. For a character $\eta:k^\times\to\C^\times$, consider the finite etale Galois cover
\[
 \pi:\mathbb G_{m,k}\longrightarrow\mathbb G_{m,k},
 \qquad Y\longmapsto Y^{q-1},
\]
whose Galois group is $k^\times$, acting by $a\cdot Y=aY$. Using the fixed identification $\overline{\Q}_\ell\simeq\C$, define $\mathcal K_\eta$ to be the $\eta^{-1}$-isotypic direct summand of $\pi_*\overline{\Q}_\ell$. It is a lisse rank-one $\overline{\Q}_\ell$-sheaf on $\mathbb G_{m,k}$.
Let $\mathcal U_{\chi(t)}$ be the geometrically constant rank-one Weil sheaf on which geometric Frobenius over $k$ acts by $\chi(t)$, allowing an arbitrary constant Weil eigenvalue, and let $m_{-1}:\mathbb G_{m,k}\to\mathbb G_{m,k}$ be the morphism $X\mapsto-X$. Define
\[
 \mathcal A_\chi=
 \mathcal U_{\chi(t)}\otimes
 m_{-1}^*\mathcal K_{\chi|_{k^\times}}\otimes
 \mathcal L_{\boldsymbol a}.
\]

For an effective zero-cycle
$Z=\sum_i n_i[x_i]$ on $\mathbb G_{m,k}$, with closed points
$x_i$ and residue fields $k_i=k(x_i)$, define
\[
 P_Z(t)=\prod_i\Nm_{k_i/k}(1-x_it)^{n_i}\in1+t\,k[t],
 \qquad
 \Tr_Z(\mathcal A_\chi)=
 \prod_i
 \Tr\!\left(\Fr_{k_i}\mid
   (\mathcal A_\chi)_{\bar x_i}\right)^{n_i}.
\]
The degree of $Z$ is $\sum_i n_i[k_i:k]$.

\begin{lemma}[Local monodromy and zero-cycle traces]\label{lem:rank-one-extension-traces}
The local monodromy of $\mathcal A_\chi$ at $X=0$ is tame. Under the identification of the punctured neighborhood of $X=\infty$ with $\operatorname{Spec}F$ by $t=X^{-1}$, its local monodromy character is $\chi$.

Let $k_d/k$ be finite, put $F_d=k_d((t))$, and let
$\chi_d=\chi\circ\Nm_{F_d/F}$. For $x\in k_d^\times$,
\[
 \Tr\!\left(\Fr_{k_d}\mid
   (\mathcal A_\chi)_{\bar x}\right)
 =
 \chi(t)^d\chi\bigl(\Nm_{k_d/k}(-x)\bigr)
 \chi_d(1-xt)^{-1}.
\]
If $Z$ has degree $j\ge1$ and
\[
 P_Z(t)=1+p_1t+\cdots+p_jt^j,\qquad p_j\ne0,
\]
then
\[
 \Tr_Z(\mathcal A_\chi)
 =\chi(t)^j\chi(p_j)\chi(P_Z(t))^{-1}.
\]
\end{lemma}
\begin{proof}
The Artin--Schreier--Witt factor is lisse at $X=0$ because
$\boldsymbol a(0)=0$, and the Kummer factor is tame there. At \(X=\infty\) the pulled-back Kummer equation is
\(Y^{q-1}=-t^{-1}\). The element \(t\) is a norm, by the
norm of \(Y^{-1}\). A residue unit \(u\) acts on \(Y\)
by \(u^{-1}\): geometric reciprocity at \(t\) acts on a
\((q-1)\)-st root of \(u\) by \(u^{-1}\), and interchanging
the two arguments of the tame symbol and inverting \(t\)
gives the assertion. The factor \(-1\) contributes nothing
on inertia. Thus the inverse eigenspace gives the value
\(\chi(u)\). At \(X=\infty\), the three tensor factors contribute respectively the unramified value $\chi(t)$, the tame character $\chi|_{k^\times}$, and the wild character represented by $\boldsymbol a(t^{-1})$. By the choice of $\boldsymbol a$, their product is $\chi$ on $F^\times=t^\Z k^\times U_F^1$.

For a character $\eta:k^\times\to\C^\times$, the Kummer cover gives, at $x\in k_d^\times$,
\[
 \Tr\!\left(\Fr_{k_d}\mid
   (\mathcal K_\eta)_{\bar x}\right)
 =\eta\!\left(\Nm_{k_d/k}(x)\right).
\]
At the $k_d$-point $x$, the constant line contributes $\chi(t)^d$,
and the Kummer factor contributes
$\chi(\Nm_{k_d/k}(-x))$. For the Artin--Schreier--Witt factor, the
geometric Frobenius translation is minus the Witt trace of
\(\boldsymbol a(x)\). On the other hand the residue pairing with
\(1-xt\) has the positive Witt trace. Indeed take the lift
\(1-[x]t\). For a polar polynomial \(P(t^{-1})\) with no
constant term the residue against its logarithmic differential
is \(-P([x])\), which cancels the reciprocity minus sign.
Applying this to the lifted Witt expression and taking trace
gives the claimed positive sign, since
\(\sum_j p^j [a_j(x)]^{p^{m-j}}\) represents the \(m\)-fold
Witt Frobenius of the length-\((m+1)\) vector modulo \(p^{m+1}\)
and trace is Frobenius invariant. Thus
\[
 \Tr\!\left(\Fr_{k_d}\mid
  (\mathcal L_{\boldsymbol a})_{\bar x}\right)
 =\chi_d(1-xt)^{-1}.
\]
Multiplying the three factors proves the closed-point formula.

For $Z=\sum_i n_i[x_i]$, multiplication of the closed-point formulas
gives the power $\chi(t)^j$. By definition of $P_Z$,
\[
 P_Z(t)=\prod_i\Nm_{k_i/k}(1-x_it)^{n_i},
\]
and its leading coefficient is
$\prod_i\Nm_{k_i/k}(-x_i)^{n_i}$. The norm compatibility of $\chi$
therefore gives the stated zero-cycle formula.
\end{proof}

Let $p_y:\mathbb G_{m,X}\times\mathbb G_{m,y}\to\mathbb G_{m,y}$ and $\operatorname{pr}_X:\mathbb G_{m,X}\times\mathbb G_{m,y}\to\mathbb G_{m,X}$ be the projections. Define the relative cohomology sheaf
\[
 \mathcal H_\chi=R^1(p_y)_!
 \bigl(\operatorname{pr}_X^*\mathcal A_\chi\otimes\AS_\Psi(y/X)\bigr).
\]
\begin{lemma}[Relative Fourier transform and determinant evaluation]\label{lem:Fourier-cohomology-evaluation}
The sheaf $\mathcal H_\chi$ is lisse of rank $\Sw_F(\chi)+1$, with local monodromy $\mathcal F_\Psi^{(0,\infty)}(\chi)$ at $y=\infty$ and determinant tame at $0$ and $\infty$. Write $H_{\chi,y}$ for its geometric stalk at $y$. More generally, let $\mathcal B$ be a rank-one lisse sheaf on $\mathbb G_{m,y}$ tame at both ends, and let $\rho_\infty$ be its local quasi-character at infinity, with parameter $z=1/y$. Then
\begin{equation}\label{eq:unified-minus-one-evaluation}
\begin{gathered}
D_F^t(\chi)=\det\bigl(\Fr_k\mid H_{\chi,-1}\bigr),\\
\rho_\infty(z)=\Tr\!\left(\Fr_k\mid\mathcal B_{\overline{-1}}\right).
\end{gathered}
\end{equation}
\end{lemma}
\begin{proof}
Put $n_\chi=\Sw_F(\chi)$. For $y\in\bar k^\times$, compact-support base change identifies the geometric stalk with
\[
H_{\chi,y}=H_c^1(\mathbb G_{m,\bar k},
 \mathcal B_{\chi,y}),\qquad
 \mathcal B_{\chi,y}=\mathcal A_\chi\otimes\AS_\Psi(y/X).
\]
The Grothendieck--Ogg--Shafarevich Euler-characteristic formula~\cite[Theorem~2.2.1.2]{Laumon}, applied to its extension by zero on $\mathbb P^1$, gives
\[
 \chi_c(\mathbb G_{m,\bar k},\mathcal B_{\chi,y})
 =-\Sw_0(\mathcal B_{\chi,y})-\Sw_\infty(\mathcal B_{\chi,y})
 =-1-n_\chi.
\]
Here $H_c^0=0$ because a lisse sheaf on the connected nonproper curve has no nonzero compactly supported section. Poincare duality identifies $H_c^2$ with the dual of the geometrically invariant sections of $\mathcal B_{\chi,y}^\vee(1)$, which vanish because its wild monodromy at zero is nontrivial. Hence $\dim H_{\chi,y}=n_\chi+1$. The constant-conductor criterion~\cite[Theorem~2.1.1(ii) and Corollary~2.1.2]{LaumonSemi} makes $\mathcal H_\chi$ lisse on $\mathbb G_{m,y}$.

We specify the coefficient argument for this criterion, also
used below. The compactification is the relative projective line
with two disjoint boundary sections, hence with finite flat
boundary. After removing constant twists choose a stable
lattice over the integers of a finite coefficient field.
At each geometric fibre the positive ramification groups have
finite \(p\)-group image. Their averaging idempotents preserve
the lattice and commute with reduction. Thus the Swan conductors
are unchanged on reduction, measured over the residue field of
the coefficients. On restriction of scalars to the prime field
both the rank and the Swan conductors acquire the same constant
factor. Here the two rank-plus-Swan terms before this restriction
sum to \(n_\chi+3\). The cited theorem gives universal local
acyclicity for the extension by zero modulo the coefficient
uniformizer. The successive quotients for its higher powers are
copies of this reduction, so the same assertion follows by the
exact triangles of vanishing cycles. Proper base change and
passage to the adic system give the assertion for compact
cohomology. Stationary phase identifies its local monodromy at $y=\infty$ with $\mathcal F_\Psi^{(0,\infty)}(\chi)$; its determinant is tame there and at $y=0$. The finite-target and infinite-target statements used here are~\cite[Propositions~2.3.2.1 and~2.3.3.1, Theorem~2.4.3]{Laumon}.

Let $\mathcal B$ be a rank-one lisse sheaf on $\mathbb G_{m,y}$ tame at $0$ and $\infty$, and let $\rho_\infty:k((z))^\times\to\C^\times$, $z=1/y$, be its local quasi-character at $\infty$ under reciprocity. Write $\mathcal B\simeq\mathcal U_\lambda\otimes\mathcal K_\eta$, where $\eta:k^\times\to\C^\times$ is a character and $\mathcal U_\lambda$ is pulled back from a rank-one sheaf on $\operatorname{Spec}k$ with geometric Frobenius eigenvalue $\lambda\in\C^\times$. The tame-symbol convention gives
\[
 \rho_\infty(z)=\lambda\eta(-1)
 =\Tr\!\left(\Fr_k\mid\mathcal B_{\overline{-1}}\right).
\]
We apply this to $\det\mathcal H_\chi$ to obtain~\eqref{eq:unified-minus-one-evaluation}.
\end{proof}

\begin{proposition}[Rank-one determinant--epsilon identity]\label{prop:unified-rank-one-bridge}
For every quasi-character $\chi$ of $F^\times$,
$\Phi_F^t(\chi)=\mathcal E_F^t(\chi)$. For another uniformizer $v$ of $F$,
\begin{equation}\label{eq:unified-rank-one-coordinate}
\frac{D_F^v(\chi)}{D_F^t(\chi)}=\chi(dv/dt).
\end{equation}
\end{proposition}
\begin{proof}
Put $n_\chi=\Sw_F(\chi)$. Suppose first that $n_\chi\ge1$. The restriction of
$\chi$ to $U_F^{n_\chi}/U_F^{n_\chi+1}\simeq k$ is nontrivial, so there is a unique
$\alpha\in k^\times$ such that
\[
 \chi(1+a t^{n_\chi})=\Psi(\alpha a)\qquad(a\in k).
\]
Put
\[
B_\chi=\sum_{p_1,\ldots,p_{n_\chi-1}\in k}
 \chi(1+p_1t+\cdots+p_{n_\chi-1}t^{n_\chi-1})^{-1}.
\]
The passage from zero-cycles to the cohomological determinant
is the Grothendieck trace formula~\cite[Equation~(1.1.1.3)]{Laumon}.
For the rank-one sheaf $\mathcal B_{\chi,y}$, whose compactly
supported cohomology is concentrated in degree one, it gives
\[
 \det(1-T\Fr_k\mid H_{\chi,y})
 =\prod_{x\in|\mathbb G_{m,k}|}
 \left(1-
  \Tr(\Fr_{k(x)}\mid
          (\mathcal B_{\chi,y})_{\bar x})
  T^{[k(x):k]}\right)^{-1}.
\]
Expanding the product proves the asserted zero-cycle coefficient
formula.  The same argument applies to every polynomial phase
in Lemma~\ref{lem:unified-polynomial-ratio}.

For the polynomial $P_Z(t)=1+p_1t+\cdots+p_jt^j$ of a degree-$j$
zero-cycle in Lemma~\ref{lem:rank-one-extension-traces}, the
reciprocal-linear kernel contributes $\Psi(-yp_{j-1}/p_j)$. Thus its
contribution to the coefficient of $T^j$ in
$\det(1-T\Fr_k\mid H_{\chi,y})$ is
\[
\chi(t)^j\chi(p_j)\chi(P_Z(t))^{-1}
 \Psi(-yp_{j-1}/p_j).
\]
At $j=n_\chi+1$, summation in $p_{n_\chi}$ forces
$p_{n_\chi+1}=-y/\alpha$ and contributes $q$. Hence
\[
D_F^t(\chi)=(-1)^{n_\chi+1}\chi(t)^{n_\chi+1}
 \chi(\alpha)^{-1}qB_\chi.
\]
On the numerical side, apply the rank-one Tate finite-sum formula
with $m=n_\chi+1$, $c(\psi_{dt})=0$, and
$\gamma=\alpha^{-1}t^{n_\chi+1}$. Writing a unit as
$x_0(1+p_1t+\cdots+p_{n_\chi}t^{n_\chi})$, its dependence on $p_{n_\chi}$ is
$\Psi(\alpha(x_0-1)p_{n_\chi})$. Summation in $p_{n_\chi}$ forces $x_0=1$ and
contributes $q$, giving
\[
\Delta_F(\chi,\psi_{dt})
=\chi(t)^{n_\chi+1}\chi(\alpha)^{-1}q^{(1-n_\chi)/2}B_\chi.
\]
Since $a_F(\chi)=n_\chi+1$ and $\chi$ is ramified, these formulas prove
$\Phi_F^t(\chi)=\mathcal E_F^t(\chi)$.

Suppose now that $n_\chi=0$, and put
\[
 G_\chi=\sum_{a\in k^\times}\chi(a)^{-1}\Psi(a).
\]
If $\chi|_{k^\times}=1$, this sum is $-1$. The degree-one trace
calculation gives
\[
 D_F^t(\chi)=-\chi(t)G_\chi.
\]
If $\chi|_{k^\times}\ne1$, the conductor-one formula~\cite[Lemma~2.9]{UedaFML}, with uniformizer $t$ and additive conductor zero, gives
\[
 q^{1/2}\Delta_F(\chi,\psi_{dt})=\chi(t)G_\chi.
\]
If $\chi|_{k^\times}=1$, the conductor-zero formula in the same lemma
gives $\Delta_F(\chi,\psi_{dt})=1$, and the inertia-invariant factor in
$\mathcal E_F^t(\chi)$ is $-\chi(t)$. Thus the determinant--epsilon
identity holds also for $n_\chi=0$.

For another uniformizer $v$, additive scaling changes the local
constant by $\chi(dv/dt)$, while $dv/dt$ is a unit and neither the
conductor nor the inertia-invariant factor changes. This gives
\eqref{eq:unified-rank-one-coordinate}.
\end{proof}

\needspace{6\baselineskip}
\subsection{Fourier determinants under finite extensions}

Let $f(t)=a_1t+\cdots+a_nt^n\in k[t]$, with $a_n\ne0$ and $p\nmid n$. For $y\in k^\times$, define
\[
Q_{\chi,f}(y)=\det\!\left(\Fr_k\mid
 H_c^1(\mathbb G_{m,\bar k},\mathcal A_\chi\otimes\AS_\Psi(yf(1/X)))\right).
\]
\begin{lemma}[Determinant ratios for polynomial phases]\label{lem:unified-polynomial-ratio}
For quasi-characters $\chi_1,\chi_2$ of $F^\times$, put $\varphi=\chi_1/\chi_2$. Then
\begin{equation}\label{eq:unified-polynomial-ratio}
\frac{Q_{\chi_1,f}(-1)}{Q_{\chi_2,f}(-1)}
=\varphi(na_nt^{n-1})
 \frac{D_F^t(\chi_1)}{D_F^t(\chi_2)}.
\end{equation}
\end{lemma}
\begin{proof}
For $j\ge1$, let $s_j(q_1,\ldots,q_j)$ be the Newton polynomial defined by
\[
s_j+q_1s_{j-1}+\cdots+q_{j-1}s_1+jq_j=0.
\]
Define
\[
G_f(y)=\sum_{q_1,\ldots,q_{n-1}\in k}
\Psi\left(
y\left(
\sum_{j=1}^{n-1}a_js_j(q_1,\ldots,q_j)
+a_ns_n(q_1,\ldots,q_{n-1},0)
\right)\right).
\]

We first prove
\begin{equation}\label{eq:fourier-polynomial-scalar}
\frac{Q_{\chi,f}(-1)}{D_F^t(\chi)}
=(-1)^{n-1}G_f(-1)\chi(na_nt^{n-1}).
\end{equation}
For $y\in k^\times$, put $n_\chi=\Sw_F(\chi)$ and
\[
 H_{\chi,f,y}=H_c^1(\mathbb G_{m,\bar k},
 \mathcal A_\chi\otimes\AS_\Psi(yf(1/X))).
\]
The Grothendieck--Ogg--Shafarevich formula~\cite[Theorem~2.2.1.2]{Laumon} gives Euler characteristic $-n_\chi-n$, from the Swan conductors $n$ at zero and $n_\chi$ at infinity. Compactly supported degree-zero cohomology vanishes on $\mathbb G_m$, and Poincare duality gives vanishing in degree two because the monodromy at zero is nontrivial. Thus the cohomology is concentrated in degree one, of dimension $n_\chi+n$.

For $n_\chi\ge1$, let $\alpha\in k^\times$ be determined by
\[
 \chi(1+a t^{n_\chi})=\Psi(\alpha a)\qquad(a\in k),
\]
and put
\[
 B_\chi=\sum_{p_1,\ldots,p_{n_\chi-1}\in k}
 \chi(1+p_1t+\cdots+p_{n_\chi-1}t^{n_\chi-1})^{-1}.
\]
Set $N=n_\chi+n$. For a degree-$N$ zero-cycle
$Z=[x_1]+\cdots+[x_N]$, write
\[
P(t)=\prod_{r=1}^N(1-x_rt)=1+p_1t+\cdots+p_Nt^N.
\]
The coefficients of
\(\prod_r(1-x_r^{-1}z)=z^N P(z^{-1})/p_N\)
are \(p_{N-j}/p_N\) at \(z^j\), so Newton's identities give
\[
\sum_{r=1}^N f(x_r^{-1})
=\sum_{j=1}^n a_j
s_j\!\left(\frac{p_{N-1}}{p_N},\ldots,\frac{p_{N-j}}{p_N}\right).
\]
Hence Lemma~\ref{lem:rank-one-extension-traces} gives the coefficient
of $T^N$ in $\det(1-T\Fr_k\mid H_{\chi,f,y})$ as
\[
\chi(t)^N
\sum_{\substack{p_1,\ldots,p_N\in k\\p_N\ne0}}
\chi(p_N)\chi(P(t))^{-1}
\Psi\left(y\sum_{j=1}^n a_j
 s_j(p_{N-1}/p_N,\ldots,p_{N-j}/p_N)\right).
\]
For fixed $p_N\ne0$, the factor $\chi(P(t))^{-1}$ depends on
$p_1,\ldots,p_{n_\chi}$, whereas the additive phase depends on
$p_{n_\chi},\ldots,p_{N-1}$. Their only possible common variable
is $p_{n_\chi}$. Since
$s_n=-nq_n$ plus a polynomial in $q_1,\ldots,q_{n-1}$, summation in
$p_{n_\chi}$ forces $p_N=-na_ny/\alpha$. After this summation, put
$q_j=p_{N-j}/p_N$ for $1\le j<n$; the remaining $s_n$-term is
$s_n(q_1,\ldots,q_{n-1},0)$. Summation over
$p_{n_\chi+1},\ldots,p_{N-1}$ therefore gives $G_f(y)$ and
\[
[T^N]\det(1-T\Fr_k\mid H_{\chi,f,y})
=\chi(t)^N\chi(-na_ny/\alpha)qB_\chi G_f(y).
\]
For $f(t)=t$, the same coefficient formula and Lemma~\ref{lem:Fourier-cohomology-evaluation} give
\[
 D_F^t(\chi)=(-1)^{n_\chi+1}\chi(t)^{n_\chi+1}\chi(\alpha)^{-1}qB_\chi.
\]
Comparing with the general formula at $y=-1$ proves~\eqref{eq:fourier-polynomial-scalar}.

If $n_\chi=0$, put
\[
 G_\chi=\sum_{a\in k^\times}\chi(a)^{-1}\Psi(a).
\]
The same calculation in degree $n$ gives
\[
[T^n]\det(1-T\Fr_k\mid H_{\chi,f,y})
=\chi(t)^n\chi(-na_ny)G_\chi G_f(y),
\]
Specializing to $f(t)=t$ and $y=-1$, Lemma~\ref{lem:Fourier-cohomology-evaluation} gives $D_F^t(\chi)=-\chi(t)G_\chi$, so~\eqref{eq:fourier-polynomial-scalar} follows. To see that the common factor $G_f(y)$ is nonzero,
apply the preceding $n_\chi\ge1$ formula to any character of Swan
conductor one; then $B_\chi=1$, and Frobenius is invertible on the
cohomology of dimension $n+1$. Division gives
\eqref{eq:unified-polynomial-ratio}.
\end{proof}

\begin{theorem}[Finite-extension formula for Fourier determinants]\label{thm:unified-finite-extension-fourier}
Let $E/F$ be finite, separable, and totally ramified. Choose a uniformizer $u$ of $E$ and write $t=f(u)$. For any two quasi-characters $\chi_1,\chi_2$ of $E^\times$,
\begin{equation*}
\frac{D_F^t(\Ind_{W_E}^{W_F}\chi_1)}
 {D_F^t(\Ind_{W_E}^{W_F}\chi_2)}
=\left(\frac{\chi_1}{\chi_2}\right)(f'(u))
 \frac{D_E^u(\chi_1)}{D_E^u(\chi_2)}.
\end{equation*}
\end{theorem}
\begin{proof}
First suppose $f\in k[u]$ has degree $n$ prime to $p$, and let $a_n$ be its leading coefficient. We apply Lemma~\ref{lem:unified-polynomial-ratio} over $E$, with uniformizer $u$. The degree $n$ need not equal $e(E/F)=v_u(f)$. Put $d_0=v_u(f')$.

For each $\chi\in\{\chi_1,\chi_2\}$, pull $\mathcal A_\chi$ back along $\mathbb G_{m,u}\to\mathbb G_{m,X}$, $u\mapsto u^{-1}$, extend this sheaf by zero at $u=0$, and take its finite direct image under $f$. At a nonzero closed critical point $a$, write $k_a=k(a)$, $f_a=[k_a:k]$, let $e_a$ be the local ramification index of $f$ at $a$, and put $d_a=\ord_a(f')$. By Lemma~\ref{lem:rank-one-extension-traces}, geometric Frobenius acts on $(\mathcal A_\chi)_{\overline{1/a}}$ by the scalar
\[
\eta_{\chi,a}=\chi(u)^{f_a}
 \chi\bigl(\Nm_{k_a/k}(-1/a)\bigr)
 \chi\bigl(\Nm_{k_a((u))/k((u))}(1-u/a)\bigr)^{-1}.
\]

Even for coincident critical values, strict localization separates the branches. Split each permutation module into constants and augmentation. The constant sheaf associated with the trivial summand extends across the branch and has no stationary contribution. The augmentation has dimension $e_a-1$, no inertia invariants, and Swan conductor $d_a-e_a+1$. Its local Fourier transform therefore has rank $d_a$, by~\cite[Theorem~2.4.3(i)]{Laumon}. It contributes the scalar $\eta_{\chi,a}^{d_a}$ to the determinant.

The branch at zero has zero special stalk and contributes $\mathcal F^{(0,\infty)}(\Ind\chi)$. The branch at infinity is tame, since $p\nmid n$, and its infinity-to-infinity contribution vanishes. Stationary phase~\cite[Proposition~2.3.3.1(iii)]{Laumon} now applies in the Grothendieck group. The translation characters, the augmentation determinants, and the signs in residue-field induction are independent of $\chi$ and cancel between $\chi_1$ and $\chi_2$. For lisseness on \(\mathbb G_{m,y}\) pull the kernel back by
\(f\) using the projection formula. The boundary Swans on the
\(u\)-torus are \(n_\chi,n\) since \(p\nmid n\), so
the argument of Lemma~\ref{lem:Fourier-cohomology-evaluation}
applies with constant sum \(n_\chi+n+2\). The quotient is tame at zero by finite-target
stationary phase and tameness at source infinity. At infinity the translation factors cancel; the remaining Fourier determinants are tame because their slopes are below one and rank-one Swan conductors are integral. Equation~\eqref{eq:unified-minus-one-evaluation} therefore gives
\begin{equation*}
\frac{Q_{\chi_1,f}(-1)}{Q_{\chi_2,f}(-1)}
=\frac{D_F^t(\Ind\chi_1)}{D_F^t(\Ind\chi_2)}
 \prod_{a\ne0}\left(\frac{\eta_{\chi_1,a}}{\eta_{\chi_2,a}}\right)^{d_a}.
\end{equation*}
For a residue extension of degree $f_a$, the determinant of the Frobenius block cycle introduces a sign but no further power $f_a$ on the residue-line Frobenius value. That sign has the same rank $d_a$ for both characters and cancels.

Put $C_a=\Nm_{k_a/k}(-a)$ and $P_a(u)=\Nm_{k_a((u))/k((u))}(1-u/a)$. Factorization of the derivative gives
\[
f'(u)=na_nu^{d_0}\prod_a(C_aP_a(u))^{d_a},\qquad
n-1=d_0+\sum_a f_ad_a.
\]
Writing $\varphi=\chi_1/\chi_2$, the residue-line quotient is
$\varphi(u)^{f_a}\varphi(C_a)^{-1}\varphi(P_a)^{-1}$. Consequently
\[
\frac{\varphi(na_nu^{n-1})}
 {\prod_a(\eta_{\chi_1,a}/\eta_{\chi_2,a})^{d_a}}
=\varphi(f'(u)).
\]
The preceding factorization, together with~\eqref{eq:unified-polynomial-ratio}, proves the theorem for polynomial $f$.

For a formal $f_0(u)$, let $d_0=v_u(f_0')<\infty$. Truncate beyond an integer $M>\max(2d_0,v_u(t),d_0+1)$ and append a nonzero term of degree $n>M$ prime to $p$. The resulting polynomial $P$ satisfies $v_u(P(u)-t)>M$ and $v_u(P'(u))=d_0$. Hensel's lemma gives a uniformizer $v\in E$ with $P(v)=t$ and $v_u(v-u)>1$. Thus $E=F(v)$ with $P(v)=t$. We apply the polynomial result in $v$, then use~\eqref{eq:unified-rank-one-coordinate} over $E$ and
$f_0'(u)=P'(v)\,dv/du$. This proves the formula in the original coordinate.
\end{proof}

\subsection{Local induction and the determinant--epsilon identity}
\begin{lemma}[Induction compatibility of Fourier and epsilon invariants]\label{lem:Fourier-induction-compatibility}
Let $E/F$ be finite and separable. For quasi-characters $\chi_1,\chi_2$ of $E^\times$,
\begin{equation}\label{eq:unified-induction-compatibility}
\frac{\Phi_F^t(\Ind_{W_E}^{W_F}\chi_1)}
     {\Phi_F^t(\Ind_{W_E}^{W_F}\chi_2)}
=
\frac{\mathcal E_F^t(\Ind_{W_E}^{W_F}\chi_1)}
     {\mathcal E_F^t(\Ind_{W_E}^{W_F}\chi_2)}.
\end{equation}
\end{lemma}
\begin{proof}
First suppose $E/F$ is totally ramified, and write $t=f(u)$ as in Theorem~\ref{thm:unified-finite-extension-fourier}. Trace--residue compatibility and the scaling law at the central point give
\[
 \psi_{dt}\circ\Tr_{E/F}=\psi_{f'(u)du},\qquad
 \Delta_E(\chi,\psi_{f'(u)du})=\chi(f'(u))\Delta_E(\chi,\psi_{du}).
\]
By local conductor induction,
\[
 a_F(\Ind_{W_E}^{W_F}\chi)=a_E(\chi)+d_{E/F}.
\]
Since the residue degree is one, the inertia-invariant Frobenius module of $\Ind_{W_E}^{W_F}\chi$ is that of $\chi$, and $q_E=q_F$. In the quotient of the two expressions~\eqref{eq:unified-two-functionals}, local epsilon induction therefore cancels the common factors $\lambda_{E/F}(\psi_{dt})$ and $q^{d_{E/F}/2}$ and gives
\[
\frac{\mathcal E_F^t(\Ind_{W_E}^{W_F}\chi_1)}
     {\mathcal E_F^t(\Ind_{W_E}^{W_F}\chi_2)}
=
\left(\frac{\chi_1}{\chi_2}\right)(f'(u))
\frac{\mathcal E_E^u(\chi_1)}{\mathcal E_E^u(\chi_2)}.
\]
If $h_i=\Sw_E(\chi_i)$, then
\[
\dim\Ind_{W_E}^{W_F}\chi_i+
\Sw_F(\Ind_{W_E}^{W_F}\chi_i)
=h_i+d_{E/F}+1,
\]
so the signs in the ratio of the two $\Phi_F^t$-values agree with those in the ratio of the two $\Phi_E^u$-values. Proposition~\ref{prop:unified-rank-one-bridge} and Theorem~\ref{thm:unified-finite-extension-fourier} now give~\eqref{eq:unified-induction-compatibility}.

For an unramified extension with residue degree $f$, finite residue-field direct image is the direct sum of the $f$ conjugate sheaves over $\bar k$. Since the Fourier kernel is defined over $k$, the transform commutes with this direct sum and its Frobenius action. Explicitly, if $\Phi_E$ acts on a Frobenius module $W$, the induced module is $W^{\oplus f}$ with
\[
 \Phi_F(w_0,\ldots,w_{f-1})=(\Phi_Ew_{f-1},w_0,\ldots,w_{f-2}).
\]
On the target choose the Frobenius lift \(\Phi_F\) with
abelianization corresponding to \(z\) under geometric
reciprocity. Then \(\Phi_E=\Phi_F^f\) corresponds to the same
\(z\) over the unramified field by transfer. Taking determinants gives
\[
 \det(-\Phi_F\mid W^{\oplus f})=\det(-\Phi_E\mid W).
\]
The same cycle acts on inertia invariants. The induction constant
for \(\psi_{dt}\) is one and \(q_F^{fa_E/2}=q_E^{a_E/2}\).
This unramified calculation applies in any rank, in particular
after the totally ramified stage, giving~\eqref{eq:unified-induction-compatibility}.
\end{proof}

\begin{theorem}[Determinant--epsilon identity]\label{thm:gl4-local-epsilon-bridge}
Let $(\sigma,V)$ be an irreducible $n$-dimensional Weil representation of $W_F$, where $n>1$. Put $S=\Sw_F(\sigma)$. Then
\begin{equation*}
D_F^t(\sigma)=(-1)^{S+n}q^{(S+n)/2}\det\sigma(t)
 \Delta_F(\sigma,\psi_{dt/t}).
\end{equation*}
\end{theorem}
\begin{proof}
Suppose first that $\sigma$ has finite image, and choose a
finite Galois extension $K/F$ through which it factors. Put
$R_F(V)=\Phi_F^t(V)/\mathcal E_F^t(V)$.
Lemma~\ref{lem:Fourier-induction-compatibility} gives
\(R_F(\Ind_{W_E}^{W_F}(\chi-1))=1\) for every intermediate field
\(E\) and every inducing line \(\chi\). These differences generate
the virtual characters of degree zero of \(G=\Gal(K/F)\).

Indeed, multiply such a character by a Brauer decomposition of
\(1_G\) from elementary subgroups. By the projection formula
it suffices to treat a degree-zero character of an elementary
group \(H\). By Brauer induction again this is an integral sum of
\(\Ind_U^H\lambda-[H:U]1_H\), with \(\lambda\) a line. Subtract
\(\Ind_U^H(\lambda-1)\). The remainder is the permutation
character minus its degree. Since \(H\) is nilpotent, there is a
chain from \(U\) to \(H\) with each subgroup normal of prime
index in the next. At each step \(A\triangleleft B\) the
difference \(\Ind_A^B1-[B:A]1_B\) is the sum of \(\nu-1\)
over characters of \(B/A\). Transitivity of induction gives
the assertion along the chain.

Apply this to \(\sigma-n1_G\). Since \(R_F(1)=1\) by
Proposition~\ref{prop:unified-rank-one-bridge}, multiplicativity
gives \(R_F(\sigma)=1\).

For general $\sigma$, the finite-image/unramified decomposition writes $\sigma$ as a finite-image representation tensored with an unramified character of Frobenius value $\alpha_{\mathrm{ur}}$. Restoring it multiplies the Fourier determinant by $\alpha_{\mathrm{ur}}^{n+\Sw_F(\sigma)}$. It multiplies the numerical epsilon factor at $\psi_{dt}$ by $\alpha_{\mathrm{ur}}^{a_F(\sigma)}$ and the invariant correction by $\alpha_{\mathrm{ur}}^{\dim V^{I_F}}$, the same total power. This proves $\Phi_F^t(\sigma)=\mathcal E_F^t(\sigma)$ without a finite-image restriction.

Irreducibility in dimension $n>1$ gives $V^{I_F}=0$, so $a_F(\sigma)=S+n$. Finally
$\Delta_F(\sigma,\psi_{dt})=\det\sigma(t)\Delta_F(\sigma,\psi_{dt/t})$ by additive scaling. Substitution in~\eqref{eq:unified-two-functionals} proves the formula.
\end{proof}
The same identity holds with any nontrivial additive character
of \(k\). Indeed, write it as \(x\mapsto\Psi(\kappa x)\) with
\(\kappa\in k^\times\) and put \(v=\kappa t\).
The new kernel \(\AS_\Psi(\kappa t/z)\) is the original kernel
in the coordinate \(v\), and \(dv=\kappa\,dt\). Thus its
determinant acquires precisely \(\det\sigma(\kappa)\) by
additive covariance. Equivalently, \(dv/v=dt/t\) and
\(\det\sigma(v)=\det\sigma(\kappa)\det\sigma(t)\).

\subsection{Determinants on a punctured line}\label{loc:punctures}

\begin{lemma}[Conversion rules for local Fourier determinants]
For a finite-inertia Weil representation \(V\) of
dimension \(r\), the determinant and zero-extension
constants satisfy the conversion rules
\eqref{eq:loc-rules}. In particular, rescaling the
differential by \(h\) multiplies the zero-extension
constant by \(\det V(h)|h|^{-r}\). The first rule
extends multiplicatively to quasi-unipotent germs
through their Grothendieck classes.
\end{lemma}

\begin{proof}
Write \(d_t(V)=(-1)^r\det V(t)\) for \(r=\dim V\), and use
\(\eps_0\) for the zero-extension constant with volume one on
the ring of integers. Our two conversion rules are
\begin{equation}\label{eq:loc-rules}
\begin{aligned}
 d_z(\mathcal F^{(0,\infty)}V)&=\eps_0(V,dt)
      =q^{a(V)/2}\Delta_F(V,\psi_{dt})\det(-\Fr_k\mid V^I),\\
 \eps_0(V,h\omega)&=\det V(h)|h|^{-r}\eps_0(V,\omega).
\end{aligned}
\end{equation}
The first line follows from \eqref{eq:unified-two-functionals} and
the preceding proof, including its rank-one case. The transformed rank is \(r+\Sw(V)\), giving exactly the sign
in the first line. For the second line, additive scaling at
spectral parameter zero with self-dual measures contributes
\(\det V(h)|h|^{-r/2}\). The self-dual measure itself changes by
\(|h|^{1/2}\), and returning to the fixed measure contributes
\(|h|^{-r/2}\) by measure homogeneity of degree \(r\).
The invariant determinant is unchanged.
For a quasi-unipotent germ let \((R,N)\) be its
Weil--Deligne data, with the same Frobenius lift on both
representations. Put \(U=R^I\) and \(L=U\cap\ker N\).
The actual inertia invariants of the germ are \(L\):
on an open subgroup inertia acts through the exponential
of the tame parameter times \(N\), and on \(\ker N\)
the remaining action is that of \(R\). The filtration by
\(\ker N^i\) is Weil stable and has the same successive
quotients for the germ and for \(R\), since the exponential
acts trivially on each quotient. Exactness therefore gives
the same Fourier determinant for both.

On the local constant side, at spectral parameter zero
the Weil--Deligne correction is
\(\det(-\Fr_k\mid U/L)\). In fact its factor at \(s\)
is \(\det(-q^{-s}\Fr_k\mid U/L)\), so the extra conductor
\(\dim(U/L)\) cancels the half-power at the centre when
returning to zero. For \(dt\) the zero-extension factor is
therefore
\[
 q^{a(R)/2}\Delta_F(R,\psi_{dt})\,
 \det(-\Fr_k\mid U/L)\det(-\Fr_k\mid L)
 =q^{a(R)/2}\Delta_F(R,\psi_{dt})\det(-\Fr_k\mid U).
\]
This gives precisely the multiplicative extension, without
assuming exactness of invariants on the original germs.
The determinant character is unchanged by the exponential,
so differential scaling also passes to these classes.
\end{proof}

\begin{lemma}\label{lem:loc-line}
Let \(\mathcal K\) on \(\mathbf P^1_k\) be lisse of rank \(r\)
off a finite set \(S\) of rational points containing infinity,
with generic germs \(V_b\) and actual stalks \(S_b\) at \(b\in S\).
Virtual classes are allowed. For \(\omega=dx\) or \(dx/x\), or
their nonzero constant multiples, include the support of the
divisor of \(\omega\) in \(S\). Then
\begin{equation}\label{eq:loc-line}
 \det(-\Fr_k\mid R\Gamma(\mathbf P^1_{\bar k},\mathcal K))^{-1}
 =q^r\prod_{b\in S}
 \frac{\eps_0(V_b,\omega)}{\det(-\Fr_k\mid S_b)} .
\end{equation}
\end{lemma}
\begin{proof}
\proofstep{1}{The determinant character}\hypertarget{proofstep:818901}{} 
Write \(\rho_b=\det V_b\). At a regular finite rational point \(a\),
\begin{equation}\label{eq:loc-fibre}
 \det(\Fr_k\mid\mathcal K_a)\prod_{b\in S}\rho_b(x-a)=1 .
\end{equation}
Here are the elementary rank-one calculations. Separate a constant
Weil character, whose values at the zero and pole cancel. The
geometric wild image of a line is finite since \(\ell\ne p\), and
the prime-to-\(p\) tame quotient on this punctured line is generated
by the puncture loops, with product one. Frobenius raises their
images to the \(q\)-th power up to inversion of the Frobenius
convention. Thus these images have order dividing \(q-1\).
The tame characters are products of Kummer characters of \(x-b\).
The symbols against \(x-a\) at \(b,a,\infty\) are
\((b-a)^{-1},a-b,-1\), with product one.
For the \(p\)-part the Artin--Schreier--Witt sequence on the affine
open gives a Witt vector of rational functions regular there.
Partial fractions in the first component, followed by subtraction
of the corresponding Witt terms and induction on the Verschiebung
filtration, separate constants and polar terms at each puncture.
For a term at \(b\) the local value on \(x-a\) is the inverse of
the Frobenius value at \(a\) by Lemma~\ref{lem:rank-one-extension-traces},
with argument \(1/(a-b)\). At infinity this term vanishes.
For a polynomial polar term at infinity use the same lemma with
argument \(a\). This proves \eqref{eq:loc-fibre}.

The same calculation for \(x\), when \(0\in S\), gives
\(\prod_{b\in S}\rho_b(x)=1\). For the Kummer factor of \(x\)
the two symbols are both \(-1\), and Witt polar terms at the two
ends have value one on their own uniformizers. Also
\(\prod_{b\in S}\rho_b(c)=1\) for \(c\in k^\times\), by the
opposite tame exponents. In particular on \(\mathbf G_m\),
\(\rho_0(x)=\rho_\infty(1/x)\). For a line extending across
zero the common value is its Frobenius value at zero.

\proofstep{2}{Excision and determinant localization}\hypertarget{proofstep:820848}{} 
First take zero stalks and suppose such an \(a\) exists. We use
\(v=1/(x-a)\), and write \(C'\) for the left hand side after
also removing \(a\), \(A_a=\det(-\Fr_k\mid\mathcal K_a)\).
Geometric determinant localization
\cite[Theorem~3.4.2]{Laumon} in the \(v\)-coordinate gives
\[
 C'q^r A_a=\prod_{b\in S}\eps_0(V_b,-dv).
\]
Indeed the exact sequence at dual zero contributes the compact
cohomology determinant and the unramified germ at new infinity
with twist \((-1)\), giving \(C'\) and \(q^r A_a\).
At dual infinity stationary phase contributes the finite local
transforms. The generic determinant extends across dual zero, since the
closed stalk terms in the specialization sequence and the
term from the lisse germ at new infinity all have trivial
inertia there. Away from dual zero the transform is lisse.
After removing the linear Artin--Schreier translations at dual
infinity, all remaining local transforms have slopes below one.
Their product determinant therefore has Swan zero by integrality
in rank one. The translations themselves extend over the finite
line, so the resulting determinant is geometrically constant. The new infinity is a lisse point, as required in
\cite[(3.4.1.1)]{Laumon}. The determinant line in
\cite[(3.4.1.3)]{Laumon} is evaluated at \(1\).
Changing each local coordinate \(v-v(b)\) to \(v(b)-v\)
negates the dual coordinate. Evaluation at \(1\) thus becomes
evaluation at \(-1\) in \eqref{eq:unified-minus-one-evaluation}
with differential \(-dv\). The signs for \(-\Fr_k\) agree
because \(-\chi_c+r=\sum_{b\in S}(r+\Sw V_b)\) on the
open set with \(a\) also removed. We now use the first
line of \eqref{eq:loc-rules} at each finite point.
Restoring \(a\) gives \(C'/A_a\). Since
\(dx=(x-a)^2(-dv)\), \(\prod_{b\in S}|x-a|_b=q\) and
\(\prod_{b\in S}\rho_b(x-a)^2=A_a^{-2}\), the second line of
\eqref{eq:loc-rules} gives \eqref{eq:loc-line} for \(dx\).
The two character identities above give the other differentials.
Excision restores precisely the indicated stalk denominators.
Indeed the quotient by extension by zero has class the sum
of the actual point classes \(S_b\). In particular for an
ordinary direct image from the open curve its stalk is
\(L\) in the notation of the preceding lemma. Dividing by
its signed determinant then retains the correction on \(U/L\).
For zero extension there is no such division.

\proofstep{3}{Descent from larger constant fields}\hypertarget{proofstep:822215}{} 
Under constant extension of degree \(d\), each generic factor
becomes its \(d\)-th power times
\((-1)^{(d-1)(r+\Sw V_b)}\). For \(dt\) decompose the unramified
permutation character into its \(d\) characters, of product
\((-1)^{d-1}\) on \(t\). The induction constant for \(dt\) is one,
and the twisting exponent is \(a(V_b)+\dim V_b^I=r+\Sw V_b\)
on semisimple constituents. We now apply \eqref{eq:loc-rules} and
norm compatibility. The corresponding stalk exponent is
\((d-1)\dim S_b\). By Grothendieck--Ogg--Shafarevich,
\(\chi=2r-\sum_{b\in S}(r+\Sw V_b-\dim S_b)\), so these signs
give exactly \((-1)^{(d-1)\chi}\) on the left. The defect thus
has trivial \(d\)-th power for any sufficiently large \(d\).
Two successive degrees suffice.
\end{proof}

\begin{corollary}\label{cor:loc-small}
In characteristic two let \(R\) at \(z=1/x\) have rank \(r\),
Swan conductor \(s\), and slopes less than one. Write \(A=\eps_0(R,dz)\),
\(d=d_z(R)\) and \(W=\mathcal F^{(\infty,0)}R\). Then
\[
 d_y(W)=q^r d^2/A,\qquad \eps_0(W,dy)=q^r d .
\]
\end{corollary}
\begin{proof}
By \cite[Theorem~2.4.3(ii)]{Laumon} the transform is
exact on this slope range, with rank \(r-s\) and Swan conductor
\(s\). Both assertions about its determinants are multiplicative
on Grothendieck classes by \eqref{eq:loc-rules}. Thus even for
quasi-unipotent inertia we may take a simple constituent, on
which inertia has finite image. Some power of Frobenius then
centralizes inertia and hence acts by a scalar. An unramified
twist makes the image finite. Indeed twisting by a constant
line of Frobenius value \(c\) commutes with Fourier transform
and multiplies \(d,A\) by \(c^r,c^{r+s}\), respectively.
The two expressions for \(d_y(W)\) each acquire \(c^{r-s}\),
and those for \(\eps_0(W,dy)\) each acquire \(c^r\).

Use the Gabber--Katz canonical extension in the coordinate
\(z=1/x\) by \cite[Theorem~2.2.2.2]{Laumon}. This realizes
\(R\) at \(x=\infty\) on a lisse sheaf on \(\mathbf G_m\)
whose germ \(U\) at \(x=0\) is tame.
Put \(A_0=\eps_0(U,dx)\). The Fourier
transform of the zero extension, shifted back to generic degree
zero, has germ \(\mathcal F^{(0,\infty)}U\) at infinity.
At zero the nearby-cycle triangle gives its generic class as
\(R\Gamma_c[1]+W\), with cohomology of the original local system.
The virtual rank of \(R\Gamma_c[1]\) is \(s\) by
Grothendieck--Ogg--Shafarevich. Both generic germs thus have
rank \(r\), also for a constant summand. Their signed
determinants agree by the identity for \(x\) above. Since
\(dx=z^{-2}dz\) in characteristic two, \eqref{eq:loc-line}
for the original zero extension and \eqref{eq:loc-rules} give
\[
 \det(-\Fr_k\mid R\Gamma_c[1])
   =q^r A_0\,q^{-2r}d^{-2}A,\qquad
 A_0=q^{-r}A_0d^{-2}A\,d_y(W).
\]
For instance, for a constant line of Frobenius value \(c\),
\(R\Gamma_c[1]\) contributes the line of value \(c\) minus
that of value \(qc\), by excision on \(\mathbf P^1\).
Its rank is zero but its signed determinant is \(q^{-1}\).
Thus \(d_y(W)=-qc\) in this case, as required.
Finally \(\mathcal F^{(0,\infty)}W=R(-1)\) by geometric
inversion. Apply \eqref{eq:loc-rules} once more.
\end{proof}

\section{Local Fourier transforms and inversion in rank two}\runningguide{Part \thepart\quad\S\thesection\qquad Local Fourier transforms and inversion in rank two}
\label{sec:fourier-preliminaries}

The Fourier transforms and scalar-minimum results in this section are
used in the three constructions with irreducible inertia.  The odd
construction begins in Section~\ref{sec:fourier}; the even inverse below
is used in Sections~\ref{rev-even-reduction} and~\ref{rev-even-higher}.

\subsection{Fourier transforms and canonical tame induction}

\begin{definition}[Local Fourier transforms]
\label{def:local-fourier-functors}
Assume $p=2$ and fix a Laurent-series presentation
$F=k((T))$.  We use the chosen nontrivial residue character
$\Psi:k\longrightarrow\{1,-1\}$ and its lift
\eqref{eq:residue-additive}.  If a coefficient field is enlarged,
the additive character is enlarged by trace.
Fix a prime $\ell_0\ne2$ and an identification
$\overline{\mathbb Q}_{\ell_0}\simeq\C$.  Laumon's local Fourier functors
are the degree-one local vanishing-cycle transforms with the
Artin--Schreier sheaf of the indicated bilinear kernel
\cite[Section~2.4]{Laumon}, with Laumon's arithmetic Weil action.

For a local Laurent-series field $B$ over $k$, write
$\operatorname{Rep}_{\ell_0}(W_B)$ for the category of finite-dimensional continuous
$\overline{\mathbb Q}_{\ell_0}$-representations of the local Weil group
with quasi-unipotent inertia, and $\operatorname{Rep}_{\ell_0,>1}(W_B)$ for its full
subcategory whose breaks are all greater than one.  For the original coordinate $b$ and dual
coordinate $T^{-1}$, the functors used below are
\[
 \mathcal F_{\Psi}^{(0,\infty)}:\operatorname{Rep}_{\ell_0}(W_{k((b))})
       \longrightarrow\operatorname{Rep}_{\ell_0}(W_F),\qquad
 \mathcal F_{\Psi}^{(\infty,\infty)}:
       \operatorname{Rep}_{\ell_0,>1}(W_{k((b^{-1}))})
       \longrightarrow\operatorname{Rep}_{\ell_0}(W_F),
\]
with kernel $\AS_\Psi(b/T)$.  Their normalizations and equivalence
statements are those of \cite[Theorem~2.4.3]{Laumon}.
For a positive odd integer $s$, write $\mathcal F_s$ for
$\mathcal F_{\Psi}^{(0,\infty)}$ if $s<4$, and for
$\mathcal F_{\Psi}^{(\infty,\infty)}$ if $s>4$.
\end{definition}

\subsection{The rank-two inverse at higher even Swan conductor}

For a twist-minimal quartic representation with irreducible inertia,
the break is nonintegral.  At even Swan conductor it is half an odd
integer.  Above Swan two, the following inverse gives a rank-two
representation on a uniquely determined tame extension.

\begin{proposition}[The even inverse and its scalar minimum]
\label{prop:even-fourier-inverse}
Let \(\Sigma\) have rank four, irreducible inertia, and Swan conductor \(2r_\Sigma\), where \(r_\Sigma\ge 3\) is odd. Put

\[
 R_x=\unr_{F_x}(q^{-1/2})
             \mathcal F^{(\infty,\infty)}_{T,x}(\Sigma),
 \qquad F_x=k((x)).
\]
The kernel is $\AS_\Psi(1/(Tx))$.

Then there is a canonical, up to Weil conjugacy, totally tamely ramified extension \(E_x/F_x\) of degree \(r_\Sigma-2\) and a representation \(V\) of \(W_{E_x}\) such that

\begin{equation*}
 R_x\simeq\Ind_{W_{E_x}}^{W_{F_x}}V,
 \qquad \dim V=2,
 \qquad\Sw_{E_x}(V)=2r_\Sigma,
\end{equation*}

and \(V\) has irreducible wild restriction. Moreover,

\[
 s_{\mathrm{inv}}(\Sigma)
   =\min_\lambda\Sw_{E_x}(V\lambda^{-1})
       \in\{1,3,\ldots,2r_\Sigma-1\}
\]

is intrinsic. A minimizing decomposition \(V=V_0 \lambda\) has \(\Sw(\lambda)=r_\Sigma\) and \(\Sw(V_0)=s_{\mathrm{inv}}(\Sigma)\).
\end{proposition}
\begin{proof}
Here is the construction of \(R_x\) from \(\Sigma\).
Take a finite Galois extension \(M/F\) killing the whole
inertia action on restriction and put \(H=\Gal(M/F)\),
\(U=\Sigma|_{W_M}\). Indeed the inertia image is finite, so
the kernel on inertia contains the intersection of inertia
with some open normal subgroup of the absolute Galois group. The slope \(r_\Sigma/2>1\) permits stationary reduction
at \((\infty,\infty)\). With phase \(1/(Tx)\), form
\[
 C=
    \bigoplus_{[D]}\Ind_{W_{F_{x,D}}}^{W_{F_x}} M_D(U),
 \qquad
 R_x=\unr_{F_x}(q^{-1/2})\otimes
       \operatorname{im}\left(\frac1{|H|}\sum_{h\in H}D_h:C\to C\right).
\]
This is \cite[Theorem~2.1, (2.3)--(2.4)]{UedaLFT}, with the
residue-character scalar included in the phase. The tame contribution vanishes at
\((\infty,\infty)\) by \cite[Proposition~3.3]{UedaLFT}.
The index \(D\) includes its residue branch.
The field \(F_{x,D}\) is fixed by the target stabilizer.
Over a splitting field the component is the tensor product of
\(U\) at the centre, the value of the Fourier kernel there and
\(H_c^1(\mathbf A^1_{\bar k},\mathcal L_\psi(P_D))\) for the
reduced residue polynomial \(P_D\). We use the transport of
\cite[Propositions~8.2--8.3]{UedaLFT} before taking the image.
The operators \(D_h\) may permute the summands, and the
projector on the whole sum commutes with target Frobenius.
Thus the image retains the arithmetic action.

Here one can check exhaustion of the components before averaging
using only the scalar disks. Work on one residue branch after
extending constants. Put \(m=e(M/F)\), write \(v\) for a uniformizer
of \(M\), and expand \(1/T=\sum_{j\ge-m}b_jv^j\).
Let \(j_0\) be the least odd exponent with \(b_j\ne0\)
(it exists by separability), and let \(s\) be the largest odd
part of a pole order. For \(j=2^i u\) with \(u\) odd, the
reduced weight at \(v_x(v)=\lambda>0\) is
\(u\lambda-2^{-i}\). The minimum is negative, and exponents
above \(j_0\) cannot lower it. Its slope starts at \(j_0\)
and ends at \(-s\). At a corner, the two extreme powers of
the initial Laurent polynomial are odd. Its derivative thus
has as many nonzero roots, with multiplicities, as the slope
drop. By \cite[Lemma~4.4 and Proposition~5.2]{UedaLFT} the
sum of \(\deg P_D-1\) above each such root is its multiplicity.
The total per branch is \(j_0+s\).

Indeed let \(A\) be the permutation representation on this
branch over the enlarged constant field. The different has
exponent \(j_0+2m-1\) by differentiating \(T\), so
\(\Sw A=j_0+m\). A generic twist by \(\AS_\Psi(c/T)\)
increases this by \(s\) by induction. At pole order \(s\)
the reduced coefficient is a nonzero additive polynomial in
\(c\) after a Frobenius power. Enlarge constants to avoid its
zeros and the finitely many characters cancelling a break-one
constituent. Thus if \(m_\alpha\) are the slope multiplicities,
\[
 \sum_{\alpha<1}(1-\alpha)m_\alpha=s,\qquad
 \sum_{\alpha>1}(\alpha-1)m_\alpha=j_0+s .
\]
The latter sum is the rank seen at \((\infty,\infty)\).
On the disjoint affine charts of \cite[Lemmas~6.3--6.4]{UedaLFT},
extension by zero followed by restriction gives the compact to
ordinary comparison on each line, and zero between distinct
lines. The comparison is invertible since the reduced phase
is wild at infinity. Hence these split summands of dimensions
\(\deg P_D-1\) exhaust the scalar stalk by proper base change
and the rank count. The unramified \(U\) simply tensors this
calculation on each branch. The calculation over enlarged
constants checks the dimension only. The maps descend by the
indicated transport, and taking \(H\)-invariants recovers the
original coefficient by the projection formula and exactness.

The rank and Swan formulas and the equivalence give rank \(2(r_\Sigma-2)\),
Swan \(2r_\Sigma\) and irreducible inertia. Applying
Lemma~\ref{lem:canonical-tame-induction} to this image with its
indicated twist gives \(E_x\) and \(V\).

Proposition~\ref{prop:scalar-untwist-integral} applies to \(V\) whenever its Swan conductor is even: its single break is then an integer, and its wild restriction is irreducible. It strictly reduces the break. Iteration terminates at a positive odd Swan conductor; Swan zero would make wild inertia act trivially on a two-dimensional irreducible wild representation. Conversely, a half-integral break cannot be reduced by a scalar character, whose break is integral. The first reduction starts at break \(r_\Sigma\), so the minimum is strictly smaller than \(2r_\Sigma\). Any character that reduces the original break has Swan conductor exactly \(r_\Sigma\); subsequent lower twists do not change it. Finally, conjugation preserves Swan conductors and scalar twists, so Lemma~\ref{lem:canonical-tame-induction} makes the minimum intrinsic.

The normalized inverse is also arithmetically involutive: applying \(\unr(q^{-1/2})\mathcal F^{(\infty,\infty)}\) twice gives the Tate twist \((-1)\) together with the unramified scalar \(q^{-1}\). Their geometric Frobenius factors cancel, and the sign pullback is the identity in characteristic two.
\end{proof}

\chapter{Whittaker models and quadratic tests}\label{ch:equal-tests}

When a quadratic test cancels the leading character of the quartic
type, a lower-rank integral can remain. We construct Whittaker vectors
that exhibit this integral and determine which values of the type
enter it. We then compare the resulting local factors of quadratic
pairs. These calculations apply to both unramified inducing degrees.

\section{Companion matrices, quadratic phases and Whittaker models}\runningguide{Part \thepart\quad\S\thesection\qquad Companion matrices, quadratic phases and Whittaker models}
\label{sec:quadratic-integral-tools}

The companion bases describe the orders on which the field characters are evaluated. At even conductor the middle quotient carries a quadratic refinement.

\subsection{Companion bases and integral orders}
\label{sec:quartic-algebra}

\begin{definition}[Unramified quartic field data]
\label{def:quartic-field-data}
Assume that $F=k((T))$ has characteristic two.  Let $K/F$ and $L/K$
be unramified quadratic extensions, with residue fields $k_2$ and
$k_4$.  Thus $|k|=q$, $|k_2|=q^2$, and $|k_4|=q^4$.
Write $\sigma$ for the nonidentity automorphism of $K/F$ and choose
a generator $\gamma$ of $\Gal(L/F)$ restricting to
$\sigma$.  All three fields use the coordinate $T$.

Choose $t\in\OO_K$ whose residue generates $k_2/k$, an element
$c\in\OO_L$ whose residue generates $k_4/k_2$, and
$v\in\OO_K^\times$.  Let $D$ and $\delta$ be integers with
$1\le\delta<D$.  Put
\begin{equation}
 a=t+T^Dc,\qquad X=t+T^\delta v,\qquad
 {p_t}=t+t^\sigma\in\OO_F^\times.
 \label{eq:quartic-parameters}
\end{equation}
Let $\Phi_a(Z)\in F[Z]$ be the minimal polynomial of $a$ and put
$g(Z)=(Z-X)(Z-X^\sigma)$.  Write
$p_X=\Tr_{K/F}X$, $n_X=\Nm_{K/F}X$, and $\rho=g(a)$.
The ordered tuple
\begin{equation}
 \mathcal E=(1,a,\rho,a\rho)
 \label{eq:polynomial-basis}
\end{equation}
will be used as an $F$-basis of $L$.
\end{definition}

\begin{proposition}
\label{prop:field-extraction}
For the data of Definition~\ref{def:quartic-field-data}, $a$ generates
$L/F$ and $X$ generates $K/F$.  The tuple $\mathcal E$ is an
$F$-basis, related to $(1,a,a^2,a^3)$ by a unipotent change of basis.
Define the units
\begin{equation*}
 e_L=v+T^{D-\delta}c,\qquad
 e_H={p_t}+T^\delta v^\sigma+T^Dc,\qquad
 b_*=T^{-2\delta}\Phi_a(X)\in K,\qquad e=e_Le_H.
\end{equation*}
Then $b_*\in\OO_K^\times$ and
\begin{equation*}
 \rho=T^\delta e_Le_H,\qquad
 b_*=\Nm_{L/K}(e_L)\,\Nm_{L/K}(e_H)^\sigma.
\end{equation*}
\end{proposition}
\begin{proof}
The residue of $X$ lies outside $k$, so $F[X]=K$.  Moreover,
$a-a^{\gamma^2}=T^D(c-c^{\gamma^2})\ne0$.  Every proper
subfield of the cyclic quartic extension $L/F$ is fixed by
$\gamma^2$, so $F[a]=L$.  Since $g$ is monic quadratic, the
transition from $(1,a,a^2,a^3)$ to $\mathcal E$ is unipotent.
This basis need not be integral in $\OO_L$.

The two factors of $g(a)$ are
$a-X=T^\delta e_L$ and $a-X^\sigma=e_H$, proving the first
identity.  In evaluating $\Phi_a$ at $X$, the two conjugates of
$a$ over $K$ contribute $T^{2\delta}\Nm_{L/K}(e_L)$.
The other two contribute $\Nm_{L/K}(e_H)^\sigma$, because
$\gamma(e_H)={p_t}+T^\delta v+T^D\gamma(c)$.
Their product proves the second identity.  The constant terms
of $e_L$ and $e_H$ are units, so $b_*$ is a unit.
Notice that $\Phi_a(X)$ is a polynomial evaluation with $X$
held fixed.  When $X\notin F$, it is not
$\Nm_{L/F}(X-a)$.
\end{proof}

\subsubsection{Companion bases and congruence quotients}

For $z\in K$, let $M_z$ be the matrix of multiplication by $z$
in the ordered basis $(1,X)$ of $K/F$.  In particular,
\begin{equation}
 M_X=\begin{pmatrix}0&n_X\\1&p_X\end{pmatrix}.
 \label{eq:quadratic-multiplication}
\end{equation}
Let $M_\rho^{\mathcal E}$ denote multiplication by $\rho$ in
the basis \eqref{eq:polynomial-basis}.

\begin{proposition}
\label{prop:block-multiplier}
There are unique $u_0,u_1,f_0,f_1\in F$ such that
\begin{equation*}
 \Phi_a(Z)=g(Z)^2+(u_1Z+u_0)g(Z)+(f_1Z+f_0).
\end{equation*}
Set $u=u_0+u_1X$ and
$V=I_2+u_1E_{12}$.  Then
\begin{equation}
 M_\rho^{\mathcal E}
   =\begin{pmatrix}0&M_{\Phi_a(X)}V\\I_2&M_uV+f_1E_{12}\end{pmatrix}.
 \label{eq:block-multiplier}
\end{equation}
\end{proposition}
\begin{proof}
Divide the monic quartic polynomial twice by the monic quadratic
$g$; this proves existence and uniqueness of $u_0,u_1,f_0,f_1$.  At $Z=a$ the identity gives
\[
 \rho^2=(u_0+u_1a)\rho+(f_0+f_1a).
\]
Also $a^2=n_X+p_Xa+\rho$.  The first two columns of
$M_\rho^{\mathcal E}$ are therefore the last two basis vectors.
Its third column is $(f_0,f_1,u_0,u_1)^t$.  Multiplying that
identity by $a$ gives the fourth column
\[
 \bigl(n_Xf_1+u_1f_0,\quad
       f_0+p_Xf_1+u_1f_1,\quad
       f_1+u_1(n_X+u_0),\quad
       u_0+u_1(p_X+u_1)\bigr)^t.
\]
These are exactly the columns of \eqref{eq:block-multiplier}.
\end{proof}

\begin{lemma}[Factorization in companion coordinates]
\label{lem:companion-factorization}
For the data of Proposition~\ref{prop:block-multiplier}, write
$U=M_uV+f_1E_{12}$.  For a $2\times2$ matrix $H$, write
$n_+(H)=\left(\begin{smallmatrix}I_2&H\\0&I_2\end{smallmatrix}\right)$.
For $j\in\GL_2(F)$, define
\[
 P_s(j)=\begin{pmatrix}0&I_2\\T^{-s}j&0\end{pmatrix}.
\]
For $z\in K^\times$, one has the exact factorization
\begin{equation*}
 P_{2\delta}(M_z)
 =n_+(UC_z^{-1})\diag(I_2,C_z)
                 (M_\rho^{\mathcal E})^{-1},
 \qquad C_z=M_{zb_*}V.
\end{equation*}
\end{lemma}
\begin{proof}
By \eqref{eq:block-multiplier}, the product of the left side with
$M_\rho^{\mathcal E}$ is
$\left(\begin{smallmatrix}I_2&U\\0&C_z\end{smallmatrix}\right)$.
\end{proof}

Put $N_2(F)=\{n(x):x\in F\}$, where
$n(x)=I_2+xE_{12}$, and put
$\mathsf K_j^{(2)}=1+T^jM_2(\OO_F)$ for $j\ge1$.
The following identity explains the elimination of a transverse
diagonal variable when the residual field unit is nonscalar.

\begin{lemma}
\label{lem:transverse-identity}
Let $z=x+yX\in\OO_K^\times$, with $y\in\OO_F^\times$.
Write $d_z=\Nm_{K/F}z$ and
\[
 c_z=\frac{d_z}{p_Xy},\qquad
 A_L=\frac{x+c_z}{y},\qquad A_R=\frac{c_z}{y}.
\]
For every $\Delta\in F$,
\begin{equation*}
 n(\Delta A_L)M_{z+\Delta c_z}n(\Delta A_R)
 =(I_2+\Delta E_{11})M_z
              +\frac{\Delta^2c_z^2}{y}E_{12}.
\end{equation*}
\end{lemma}
\begin{proof}
One has
\[
 M_z=\begin{pmatrix}x&n_Xy\\y&x+p_Xy\end{pmatrix},
 \qquad d_z=x^2+p_Xxy+n_Xy^2.
\]
Expand the left side using $M_{z+\Delta c_z}=M_z+\Delta c_zI_2$.
Its coefficient of $\Delta$ is $E_{11}M_z$, by
$p_Xyc_z=d_z$.  Its coefficient of $\Delta^2$ is
\[
 \bigl(c_z(A_L+A_R)+yA_LA_R\bigr)E_{12}
             =c_z^2y^{-1}E_{12}.
\]
The cubic term vanishes since $E_{12}^2=0$.
\end{proof}

\begin{lemma}[Elimination of a transverse diagonal variable]
\label{lem:eliminate-transverse-diagonal}
Let $\ell\ge1$, and let $\mathcal W:\GL_2(F)\to\C$ be left
invariant under $N_2(F)$ and right invariant under both
$N_2(T^\ell\OO_F)$ and $\mathsf K_{\ell+1}^{(2)}$.  For $z$ as in
Lemma~\ref{lem:transverse-identity} and $\eta\in\OO_F$, one has
\begin{equation}
 \mathcal W((I_2+T^\ell\eta E_{11})M_z)
       =\mathcal W(M_{z+T^\ell\eta c_z}).
 \label{eq:transverse-invariance}
\end{equation}
If $C\subset\OO_K/T^{\ell+1}\OO_K$ is the complete fiber of a fixed
nonscalar unit class modulo $T^\ell$, then
\begin{equation*}
 \sum_{\eta\in k}\sum_{z\in C}
  \mathcal W((I_2+T^\ell\eta E_{11})M_z)
       =q\sum_{z\in C}\mathcal W(M_z).
\end{equation*}
\end{lemma}
\begin{proof}
Set $\Delta=T^\ell\eta$ in the matrix identity with quadratic error
$\Delta^2c_z^2y^{-1}E_{12}$.  Its error becomes a right
$\mathsf K_{2\ell}^{(2)}$ factor, which acts trivially because
$2\ell\ge\ell+1$.  The two unipotent factors also act trivially by
the assumed invariances.  This proves
\eqref{eq:transverse-invariance}.  The residue $\overline{c_z}$ is
constant on $C$, so each shift $z\mapsto z+T^\ell\eta c_z$ permutes
$C$.  Summing the first identity proves the second.

Here the fiber retains the hypothesis on $z$ in
Lemma~\ref{lem:transverse-identity}: its reduction modulo $T$
is nonscalar. This distinction matters for $\ell>1$.
For instance let $\ell=2$, $z_0=1+TX$ and consider the
indicator that the bottom row and determinant of a matrix
are congruent to those of $M_{z_0}$ modulo $T^3$.
It has all three invariances: the first bottom entry is
divisible by $T$ on the support, so the right unipotent
changes the second entry by an element of $T^3\OO_F$.
In the fiber of $z_0$ modulo $T^2$ the bottom row fixes
$z$ modulo $T^3$, and the determinant then forces $\eta=0$.
The two sums would therefore be $1$ and $q$ if merely
being nonscalar modulo $T^2$ sufficed.
\end{proof}

For a product of quartic and quadratic Whittaker functions, the
three invariances must be checked from the vectors and
characters.  Lemma~\ref{lem:Whittaker-invariances} supplies that
check under explicit hypotheses.
The scalar-residue situation has $\bar y=0$, so this change of
variables is not defined.  That is the conceptual reason for
separating the two residue cases.  The scalar situation must be
treated by its Heisenberg character, not by division by $y$.

\subsubsection{Character values on integral orders}

\begin{proposition}
\label{prop:polynomial-order}
For the data of \eqref{eq:quartic-parameters},
\begin{equation*}
 \OO_F[a]=\OO_K+T^D\OO_L.
\end{equation*}
In particular its index in $\OO_L$ is $q^{2D}$.
For $D=3$ and $\delta=1$, one has
\begin{equation*}
 e\notin\OO_F[a]^\times,\qquad e^2\in\OO_F[a]^\times.
\end{equation*}
There is a finite-order quasi-character of $L^\times$ trivial
on $\OO_F[a]^\times$ and taking the value $-1$ at $e$.
\end{proposition}
\begin{proof}
The inclusion into $\OO_K+T^D\OO_L$ is immediate.  The finite $\OO_F$-module $\OO_a=\OO_F[a]$ is closed in $L$.
Let $t_0\in k_2$ be the constant coefficient of $t$.
The sequence $a^{q^{2n}}$ converges to $t_0$, and every term belongs
to $\OO_a$.  Hence $t_0\in\OO_a$.  Its residue generates $k_2/k$, so
$\OO_K=\OO_F[t_0]\subset\OO_a$.
Since $a-t=T^Dc$ and $\OO_L=\OO_K\oplus\OO_Kc$,
the reverse inclusion follows.  The second direct summand has
index $q^{2D}$ after multiplication by $T^D$.

Write $\tau_c=\Tr_{L/K}c$ and $\nu_c=\Nm_{L/K}c$.
For $D=3$ and $\delta=1$, the coefficient of $c$ in $e$ in the
$K$-basis $(1,c)$ is
\[
 T^2{p_t}+T^3(v+v^\sigma)+T^5\tau_c.
\]
Its valuation is exactly two, proving $e\notin\OO_F[a]$.
Squaring in characteristic two and using
$c^2=\tau_cc+\nu_c$ shows that the coefficient of $c$ in
$e^2$ has valuation at least four.  Thus $e^2$ belongs to the
order.  Its residue in the quadratic coefficient field is nonzero,
so $e^2$ is a unit of this complete local order.

The class of $e$ in the finite abelian group
$\OO_L^\times/\OO_F[a]^\times$ has order two.
Characters of a finite abelian group separate its points;
choose one taking this class to $-1$, and extend it to
$L^\times$ by assigning value one to $T$.
\end{proof}

The last assertion shows why ordinary-character information alone
cannot determine the field-multiplier coefficient in this example.
Two labels can agree on the polynomial order and disagree at
$e$.  A correct normalized comparison must retain that value.

\subsection{Quadratic refinements of local quasi-characters}

The finite-field identities of Proposition~\ref{prop:middle-norm-gauss}
will now be realized by fixed local quasi-characters and ordinary coefficients.

\begin{definition}[Local middle-character data]
\label{def:local-middle-data}
Let ${F_0}$ be a complete discretely valued field of characteristic two
with residue field ${k_0}$, and let ${E_0}/{F_0}$ be its unramified quadratic
extension, with residue field ${l_0}$.  Fix a uniformizer $T$ and compatible coefficient-field
embeddings, so that ${F_0}={k_0}((T))$ and ${E_0}={l_0}((T))$.  Let $\psi_{F_0}:{F_0}\longrightarrow\C^\times$ be an additive
character trivial on $T\OO_{F_0}$ and nontrivial on
$\OO_{F_0}$, inducing $\Psi_{k_0}$ on the residue field.  Set
$\psi_{E_0}=\psi_{F_0}\circ\Tr_{{E_0}/{F_0}}$; its residue character
is $\Psi_{l_0}$.

Fix $n\ge1$.  Let
$\zeta_0:{F_0}^\times\longrightarrow\C^\times$ and
$\lambda_0:{E_0}^\times\longrightarrow\C^\times$ be continuous
quasi-characters of Swan depths $2n$ and $2n-1$, respectively.
Choose ordinary coefficients ${v_{\mathrm{mid}}}\in\OO_{F_0}^\times$ and
${c_{\mathrm{mid}}}\in\OO_{E_0}^\times$ such that
\begin{align}
 \zeta_0(1+z)&=\psi_{F_0}(T^{-2n}v_{\mathrm{mid}}z)
       &&(z\in T^{n+1}\OO_{F_0}),\label{eq:middle-zeta-ordinary}\\
 \lambda_0(1+z)&=\psi_{E_0}(T^{-(2n-1)}c_{\mathrm{mid}}z)
       &&(z\in T^n\OO_{E_0}).
\notag
\end{align}
For these choices put
\[
 \chi_0=\lambda_0\,(\zeta_0\circ\Nm_{{E_0}/{F_0}}),
 \qquad {a_{\mathrm{mid}}}={v_{\mathrm{mid}}}+Tc_{\mathrm{mid}},\qquad v_0=\overline {v_{\mathrm{mid}}}\in {k_0}^\times.
\]
\end{definition}

\begin{lemma}[Ordinary coefficients under the quadratic norm]
\label{rev-middle-norm-coefficient}
The ordinary coefficients in Definition~\ref{def:local-middle-data} exist.
The resulting character $\chi_0$ has Swan depth $2n$ and ordinary
coefficient $a_{\mathrm{mid}}$ on $U_{E_0}^{n+1}$.
\end{lemma}
\begin{proof}
On the indicated subgroups, products of increments are beyond the
respective Swan depths. Additive duality therefore gives ordinary
coefficients, which are units because the last conductor digits are nontrivial.
For $z\in T^{n+1}\OO_{E_0}$ the quadratic norm gives
$N(1+z)=1+\Tr(z)+N(z)$ with $N(z)\in T^{2n+2}\OO_{F_0}$.
The ordinary laws in the definition then give
$\chi_0(1+z)=\psi_{E_0}(T^{-2n}(v_{\mathrm{mid}}+Tc_{\mathrm{mid}})z)$.
The coefficient in parentheses is a unit and the unramified residue
trace is surjective, so the last nontrivial digit is $2n$.
\end{proof}

\begin{lemma}[Well-defined middle functions]
\label{lem:middle-lift-independence}
For the local data of Definition~\ref{def:local-middle-data}, with the ordinary coefficients of Lemma~\ref{rev-middle-norm-coefficient}, and residue
elements $s\in {k_0}$ and $x\in {l_0}$, choose arbitrary lifts
$\widetilde s\in\OO_{F_0}$ and $\widetilde x\in\OO_{E_0}$.
The functions
\begin{equation}
 \begin{aligned}
 R_{\zeta_0,v_{\mathrm{mid}}}(s)
 &=\frac{\zeta_0(1+T^n\widetilde s)}
        {\psi_{F_0}(T^{-n}v_{\mathrm{mid}}\widetilde s)},\\
 R_{\chi_0,a_{\mathrm{mid}}}(x)
 &=\frac{\chi_0(1+T^n\widetilde x)}
        {\psi_{E_0}(T^{-n}a_{\mathrm{mid}}\widetilde x)}.
 \end{aligned}
 \label{eq:middle-local-functions}
\end{equation}
are independent of these lifts, with ${v_{\mathrm{mid}}}$ and ${a_{\mathrm{mid}}}$ held fixed.
Moreover, $R_{\zeta_0,{v_{\mathrm{mid}}}}$ satisfies
\eqref{eq:middle-refinement-law}, and
\begin{equation*}
 R_{\chi_0,{a_{\mathrm{mid}}}}(x)
 =R_{\zeta_0,{v_{\mathrm{mid}}}}(\Tr_{{l_0}/{k_0}}x)
       \Psi_{k_0}(v_0\Nm_{{l_0}/{k_0}}x).
\end{equation*}
\end{lemma}

\begin{proof}
For $H_0=F_0$ or $E_0$, suppose that a continuous quasi-character
$\eta:{H_0}^\times\longrightarrow\C^\times$ has ordinary coefficient $A$ on $U_{H_0}^{n+1}$.  If a lift $u$ is replaced
by $u+Tw$, the quotient of the corresponding middle functions is
\[
 \psi_{H_0}\!\left(T^{-2n}A T^{n+1}w
          \left(\frac1{1+T^nu}-1\right)\right)=1.
\]
Indeed, the argument belongs to $T\OO_{H_0}$.
This proves lift independence.  We may consequently use the fixed
coefficient-field embeddings for all remaining calculations.

The product of $1+T^ns$ and $1+T^nt$, modulo $U_{F_0}^{2n+1}$,
differs from $1+T^n(s+t)$ by $1+T^{2n}st$.
Equation~\eqref{eq:middle-zeta-ordinary} therefore gives the
refinement law for $R_{\zeta_0,{v_{\mathrm{mid}}}}$.  Finally,
\[
 \Nm_{{E_0}/{F_0}}(1+T^nx)
 =1+T^n\Tr_{{l_0}/{k_0}}x
            +T^{2n}\Nm_{{l_0}/{k_0}}x.
\]
After applying $\zeta_0$, the last term contributes
$\Psi_{k_0}(v_0\Nm_{{l_0}/{k_0}}x)$.  This follows by dividing by
$1+T^n\Tr_{{l_0}/{k_0}}x$ and reducing modulo
$U_{F_0}^{2n+1}$; here $3n\ge2n+1$.  The factor supplied by the ordinary-character formula for
$\lambda_0$ is
$\psi_{E_0}(T^{-n+1}c_{\mathrm{mid}}x)$, which cancels the $Tc_{\mathrm{mid}}$ part of the
denominator in \eqref{eq:middle-local-functions}.
Trace compatibility gives the claimed expression for
$R_{\chi_0,{a_{\mathrm{mid}}}}$.
\end{proof}

\begin{lemma}[Parity and the choice of ordinary coefficient]
\label{lem:ordinary-coefficient-parity}

At even Swan conductor $2n$, removing the ordinary linear part from a
quasi-character on $U_{H_0}^n$, for $H_0=F_0$ or $E_0$, leaves a
$\mu_4$-valued quadratic refinement.  At odd Swan conductor $2n-1$,
the restriction to this subgroup is additive.  In the notation of
Lemma~\ref{lem:middle-lift-independence}, replacing $v_{\mathrm{mid}}$ by
$v_{\mathrm{mid}}+T^ne$, with $e\in\OO_{F_0}$, preserves
\eqref{eq:middle-zeta-ordinary} and multiplies $R_{\zeta_0,v_{\mathrm{mid}}}(s)$
by $\Psi_{k_0}(-\overline e s)$.
\end{lemma}
\begin{proof}
Multiplication of $1+T^nu$ and $1+T^nw$ produces the term
$T^{2n}uw$.  A character of Swan conductor $2n$ can detect this
term; one of Swan conductor $2n-1$ kills it.  The refinement law and
the assertion about its values follow from
Lemma~\ref{lem:middle-lift-independence} and
\eqref{eq:middle-refinement-law}.  The last assertion follows by
substituting the new ordinary coefficient into
\eqref{eq:middle-local-functions}.
\end{proof}

The polarization in characteristic two does not determine the
refinement.  For the norm pullback, Proposition~\ref{prop:middle-norm-gauss}
gives the entire phase as $-R_{\zeta_0,v_{\mathrm{mid}}}(\tau)$.
Consequently the ordinary coefficient must be fixed when its middle
Gauss sum is specified; changing a residue lift has no such effect.

\subsubsection{Critical shifts and opposite middle phases}

\begin{proposition}[Critical shift and the inverse-character prefactor]
\label{prop:inverse-character-critical-shift}

We use the local data of Definition~\ref{def:local-middle-data}.  Set
$\tau=(\alpha_{\Psi} v_0)^{-1/2}$, and choose $\omega\in {l_0}$ of relative
trace one.  Regard $b=\omega\tau$ as an element of $\OO_{E_0}$
through the fixed coefficient field, and put
\[
 {a_{\mathrm{mid}}}'={a_{\mathrm{mid}}}(1+T^nb).
\]
The coefficient ${a_{\mathrm{mid}}}'$ gives the same ordinary character on
$U_{E_0}^{n+1}$.  Define the inverse-character middle sum and its
critical prefactor by
\[
 \mathcal G_{\chi_0}(A)=\frac1{q_0}\sum_{x\in {l_0}}R_{\chi_0,A}(x)^{-1},
 \qquad
 \mathcal P_{\chi_0}(A)=\chi_0^{-1}(A)\psi_{E_0}(T^{-2n}A)
 \quad(A={a_{\mathrm{mid}}},{a_{\mathrm{mid}}}').
\]
Then
\begin{align*}
 \frac1{q_0}\sum_{x\in {l_0}}R_{\chi_0,{a_{\mathrm{mid}}}}(x)
    &=-R_{\zeta_0,{v_{\mathrm{mid}}}}(\tau),
 &\frac1{q_0}\sum_{x\in {l_0}}R_{\chi_0,{a_{\mathrm{mid}}}'}(x)&=1,
 \\
 \mathcal G_{\chi_0}({a_{\mathrm{mid}}})&=\bigl(-R_{\zeta_0,{v_{\mathrm{mid}}}}(\tau)\bigr)^{-1},
 &\mathcal G_{\chi_0}({a_{\mathrm{mid}}}')&=1,
 \\
 \frac{\mathcal P_{\chi_0}({a_{\mathrm{mid}}}')}{\mathcal P_{\chi_0}({a_{\mathrm{mid}}})}
    &=\bigl(-R_{\zeta_0,{v_{\mathrm{mid}}}}(\tau)\bigr)^{-1}.
 &&
\end{align*}
In particular,
\begin{equation*}
 \mathcal P_{\chi_0}({a_{\mathrm{mid}}})\mathcal G_{\chi_0}({a_{\mathrm{mid}}})
   =\mathcal P_{\chi_0}({a_{\mathrm{mid}}}')\mathcal G_{\chi_0}({a_{\mathrm{mid}}}')
   =\mathcal P_{\chi_0}({a_{\mathrm{mid}}}').
\end{equation*}
\end{proposition}

\begin{proof}
Since ${a_{\mathrm{mid}}}'-{a_{\mathrm{mid}}}\in T^n\OO_{E_0}$, it does not affect the ordinary
character on $U_{E_0}^{n+1}$.  Directly from the denominators,
\[
 R_{\chi_0,{a_{\mathrm{mid}}}'}(x)
 =R_{\chi_0,{a_{\mathrm{mid}}}}(x)\Psi_{l_0}(-v_0bx)
 =R_{\chi_0,{a_{\mathrm{mid}}}}(x)\Psi_{l_0}(v_0bx).
\]
We apply Lemmas~\ref{lem:middle-refinement-translation} and
\ref{lem:middle-lift-independence}.  They give the direct averages of
$R_{\chi_0,{a_{\mathrm{mid}}}}$ and $R_{\chi_0,{a_{\mathrm{mid}}}'}$, and
$R_{\chi_0,{a_{\mathrm{mid}}}}(b)=-R_{\zeta_0,{v_{\mathrm{mid}}}}(\tau)$.
Complex conjugation gives the two asserted values of
$\mathcal G_{\chi_0}$,
since Lemma~\ref{lem:ordinary-coefficient-parity} puts the
middle functions in $\mu_4$ and their normalized sums have absolute
value one.  Finally,
\[
 \frac{\mathcal P_{\chi_0}({a_{\mathrm{mid}}}')}{\mathcal P_{\chi_0}({a_{\mathrm{mid}}})}
 =\chi_0^{-1}(1+T^nb)\psi_{E_0}(T^{-n}a_{\mathrm{mid}}b)
 =R_{\chi_0,{a_{\mathrm{mid}}}}(b)^{-1}.
\]
The inverse convention in the proposition is fixed by the exact
factorization
\[
 \chi_0^{-1}\!\bigl({a_{\mathrm{mid}}}(1+T^n\widetilde x)\bigr)
 \psi_{E_0}\!\bigl(T^{-2n}{a_{\mathrm{mid}}}(1+T^n\widetilde x)\bigr)
 =\mathcal P_{\chi_0}({a_{\mathrm{mid}}})R_{\chi_0,{a_{\mathrm{mid}}}}(x)^{-1}.
\]
This proves the prefactor transformation and the compensation.
\end{proof}

Proposition~\ref{prop:inverse-character-critical-shift} transfers the old middle phase to the critical prefactor.  The new normalized middle sum is $+1$;
its simplification requires the simultaneous change in the critical
prefactor $\mathcal P_{\chi_0}$.

\begin{proposition}[Opposite middle phases with the same ordinary coefficient]
\label{rem:middle-f4-example}
Over $F_0=\mathbb F_4((T))$, there are two quasi-characters of Swan
conductor two with the same ordinary coefficient whose normalized
quadratic norm-pullback Gauss sums are $-1$ and $+1$, respectively.
They can be combined with the same regular quasi-character of Swan
conductor one over the unramified quadratic extension $E_0/F_0$.
\end{proposition}
\begin{proof}

\noindent\proofstep{1}{Quadratic refinements}\hypertarget{proofstep:850966}{}  Take ${k_0}=\mathbb F_4=\mathbb F_2(\vartheta_4)$ with
$\vartheta_4^2+\vartheta_4+1=0$, and use
$\Psi_{k_0}(s)=(-1)^{\Tr_{{k_0}/\mathbb F_2}(s)}$.
Set $v_0=1$, so $\alpha_{\Psi}=1$ and $\tau=1$.  Define
\[
 R_+(u+w\vartheta_4)=i^w(-1)^{uw}\quad(u,w\in\mathbb F_2),
 \qquad R_-(s)=R_+(s)\Psi_{k_0}(\vartheta_4 s).
\]
These are two refinements with the same polarization.

\noindent\proofstep{2}{Norm-pullback sums}\hypertarget{proofstep:851518}{}  Let ${l_0}={k_0}(\omega)$ with $\omega^2+\omega+\vartheta_4=0$, and equip it
with $\Psi_{l_0}=\Psi_{k_0}\circ\Tr_{{l_0}/{k_0}}$.
This polynomial is irreducible because
$\Tr_{{k_0}/\mathbb F_2}(\vartheta_4)=1$.
For
\[
 \mathcal R_{\Nm,\pm}(x)=R_\pm(\Tr_{{l_0}/{k_0}}x)
                         \Psi_{k_0}(\Nm_{{l_0}/{k_0}}x),
\]
Proposition~\ref{prop:middle-norm-gauss} gives
\[
 \frac14\sum_{x\in {l_0}}\mathcal R_{\Nm,+}(x)=-1,
 \qquad
 \frac14\sum_{x\in {l_0}}\mathcal R_{\Nm,-}(x)=+1.
\]

\noindent\proofstep{3}{Characters of Swan two}\hypertarget{proofstep:852117}{}  Take ${F_0}={k_0}((T))$ and
$\psi_{F_0}(\sum_j a_jT^j)=\Psi_{k_0}(a_0)$.  On $U_{F_0}^1/U_{F_0}^3$, define
\[
 \zeta_{0,\pm}(1+Ts+T^2t)=R_\pm(s)\Psi_{k_0}(t)
 \qquad(s,t\in {k_0}).
\]
The refinement law makes these multiplicative characters.
Extend them trivially on $T^{\mathbb Z}$ and ${k_0}^\times$.
The extensions are continuous quasi-characters of ${F_0}^\times$
with Swan depth two and the same ordinary coefficient ${v_{\mathrm{mid}}}=1$
on $U_{F_0}^2$.  Their quotient is the character
$1+Ts+T^2t\mapsto\Psi_{k_0}(\vartheta_4 s)$, which is trivial on $U_{F_0}^2$.

\noindent\proofstep{4}{The regular character over the quadratic field}\hypertarget{proofstep:852736}{}  Take ${E_0}={l_0}((T))$, use
$\psi_{E_0}=\psi_{F_0}\circ\Tr_{{E_0}/{F_0}}$, and choose the
continuous quasi-character of Swan depth one defined on $U_{E_0}^1/U_{E_0}^2$ by
$\lambda_0(1+Tx)=\Psi_{l_0}(\omega x)$.  Then ${c_{\mathrm{mid}}}=\omega$ and ${a_{\mathrm{mid}}}=1+T\omega$ for both
choices $\zeta_{0,+}$ and $\zeta_{0,-}$.  For coefficient-field lifts $x\in {l_0}$,
\[
 \psi_{E_0}(T^{-1}a_{\mathrm{mid}}x)=\Psi_{l_0}(\omega x)=\lambda_0(1+Tx),
\]
so the $\lambda_0$ factor cancels exactly, leaving $\mathcal R_{\Nm,\pm}(x)$.
The chosen coefficient $\omega\notin {k_0}$ also makes $\lambda_0$ regular
for ${E_0}/{F_0}$.  Thus even absolute residue degree restricts the phase to a sign,
but does not fix that sign.
\end{proof}

\subsubsection{Norm pullback and the half-conductor twist}

\begin{lemma}[Hyperbolic phase]
\label{lem:finite-hyperbolic-phase}

For $d_{\mathrm{hyp}}\in {k_0}^\times$ and ${a_{\mathrm{lin}}},{b_{\mathrm{lin}}}\in {k_0}$,
\begin{equation*}
 \frac1{q_0}\sum_{x,y\in {k_0}}
       \Psi_{k_0}(d_{\mathrm{hyp}} xy+a_{\mathrm{lin}}x+b_{\mathrm{lin}}y)
       =\Psi_{k_0}(-a_{\mathrm{lin}}b_{\mathrm{lin}}/d_{\mathrm{hyp}}).
\end{equation*}
\end{lemma}

\begin{proof}
One has
\[
 d_{\mathrm{hyp}} xy+a_{\mathrm{lin}}x+b_{\mathrm{lin}}y
 =d_{\mathrm{hyp}}(x+{b_{\mathrm{lin}}}/d_{\mathrm{hyp}})(y+{a_{\mathrm{lin}}}/d_{\mathrm{hyp}})-a_{\mathrm{lin}}b_{\mathrm{lin}}/d_{\mathrm{hyp}}.
\]
Translation preserves the summation set, and additive
orthogonality gives
\[
 \sum_{x,y\in k_0}\Psi_{k_0}(d_{\mathrm{hyp}}xy)=q_0.
\]
\end{proof}

In characteristic two Lemma~\ref{lem:finite-hyperbolic-phase} gives the affine hyperbolic sum phase $\Psi_{k_0}(a_{\mathrm{lin}}b_{\mathrm{lin}}/d_{\mathrm{hyp}})$.
It is one precisely when that argument lies in the kernel of
$\Psi_{k_0}$.  For example, with the trace character of
Proposition~\ref{rem:middle-f4-example}, the choice
$d_{\mathrm{hyp}}={a_{\mathrm{lin}}}=1$, ${b_{\mathrm{lin}}}=\vartheta_4$ gives phase $-1$.
Completing a hyperbolic expression by an affine translation
therefore requires retaining its constant phase.

\begin{proposition}[A quadratic twist at half the Swan conductor]
\label{prop:quadratic-midpoint-tate}
Let $L/K$ be the unramified quadratic extension in characteristic two,
with residue fields $k_4/k_2$, and let $\psi_L=\psi_K\circ\Tr_{L/K}$.
We use the residue-character normalization of Section~\ref{sec:normalizations}.
Let $\chi$ be a quasi-character of $K^\times$ of Swan conductor $2\ell$,
where $\ell\ge1$, and let $\lambda$ be a quasi-character of $L^\times$
of Swan conductor at most $\ell$. Choose $z\in\OO_K^\times$ such that
\[
 \chi(1+x)=\psi_K(T^{-2\ell}zx)\qquad(x\in T^{\ell+1}\OO_K),
\]
and define $c\in k_4$ by
\[
 \lambda(1+T^\ell\widetilde x)=\Psi_4(cx)\qquad(x\in k_4),
 \qquad \Psi_4=\Psi_2\circ\Tr_{k_4/k_2}.
\]
Then, for every $s\in\C$,
\begin{equation*}
 \frac{\eps(s,(\chi\circ N_{L/K})\lambda,\psi_L)}
      {\eps(s,\chi\circ N_{L/K},\psi_L)}
 =\Psi_2\!\left(\frac{N_{k_4/k_2}c}{\bar z}\right)
  \frac{\eps(s,\chi(\lambda|_{K^\times}),\psi_K)}
       {\eps(s,\chi,\psi_K)}.
\end{equation*}
The quasi-characters in this identity retain their values on
uniformizers and residue-field units.
\end{proposition}
\begin{proof}
All four quasi-characters have Swan conductor $2\ell$, so the powers
involving $s$ cancel in each ratio. At $s=1/2$, use the
finite Tate sum with parameter $T^{2\ell}$.
For $M=K,L$, write $q_M$ for its residue cardinality and set
$X_K=\chi$, $X_L=\chi\circ N_{L/K}$ and
$\lambda_K=\lambda|_{K^\times}$, $\lambda_L=\lambda$.
The ordinary coefficient of $X_M$ is $T^{-2\ell}z$.

In the sum over $\OO_M^\times/U_M^{2\ell+1}$, first sum over
$U_M^{\ell+1}/U_M^{2\ell+1}$. Orthogonality gives zero unless the
unit argument is congruent to $z$ modulo $T^\ell$, and gives
$q_M^\ell$ otherwise. The remaining arguments are
$z(1+T^\ell\widetilde x)$ with $x$ in the residue field $k_M$.
Put
\[
 R_M(x)=X_M(1+T^\ell\widetilde x)^{-1}
             \psi_M(T^{-\ell}z\widetilde x),\qquad
 G_M=q_M^{-1/2}\sum_{x\in k_M}R_M(x),
\]
where the lifts are the constant-field lifts. Multiplication in
$U_M^\ell/U_M^{2\ell+1}$ gives
\[
 R_M(x)R_M(y)=R_M(x+y)\Psi_M(\bar zxy).
\]
The norm identity
\[
 N_{L/K}(1+T^\ell\widetilde x)
 =1+T^\ell\widetilde{\Tr x}+T^{2\ell}\widetilde{N x}
\]
and the ordinary character at level $2\ell$ give exactly
\[
 R_L(x)=R_K(\Tr_{k_4/k_2}x)\Psi_2(\bar z N_{k_4/k_2}x).
\]
The Gauss sums are nonzero by Proposition~\ref{prop:middle-norm-gauss}.
Write $c_L=c$ and $c_K=\Tr_{k_4/k_2}c$.
Twisting the finite Tate sum by $\lambda_M$ therefore gives
\[
 \frac{\eps(1/2,X_M\lambda_M,\psi_M)}
      {\eps(1/2,X_M,\psi_M)}
 =\lambda_M(T^{2\ell}/z)
    \frac{\sum_xR_M(x)\Psi_M(c_Mx)}{\sum_xR_M(x)}
 =\frac{\lambda_M(T^{2\ell}/z)}{R_M(c_M/\bar z)}.
\]
The last equality is the translation identity for a quadratic
refinement; it follows by replacing $x$ with $x+c_M/\bar z$.
The two multiplicative factors $\lambda_M(T^{2\ell}/z)$ are
identical. Dividing the two displayed ratios and using the norm
identity for $R_L$ leaves
\[
 \frac{R_K(\Tr(c/\bar z))}{R_L(c/\bar z)}
 =\Psi_2(\bar z N(c/\bar z))
 =\Psi_2(N(c)/\bar z),
\]
as asserted. No uniformizer normalization was imposed.
\end{proof}

\subsection{Whittaker vectors and the finite Heisenberg action}

The companion orders of \S\ref{sec:quartic-algebra} determine the groups on which the ordinary characters are prescribed.

\subsubsection{Matching characters and Whittaker congruences}

In each of the following families the leading quartic character
comes from the unramified quadratic field. An inverse leading
character in the test exposes the representation of the centralizer.
\begin{definition}[Matching quadratic data]
\label{def:matching-quadratic-families}
The following two families have matching quadratic leading
coefficients.
\begin{enumerate}
\item For the unramified quartic type, in the tower
\(F\subset K\subset L\), the labels satisfy
\[
 \Gamma=\lambda(\xi\circ N_{L/K}),\qquad
 \eta=\xi^{-1}\zeta,\qquad
 m=\Sw(\xi)>0,\quad h_0=\Sw(\lambda)<m,\quad h=\Sw(\zeta)<m.
\]
The leading coefficient of \(\xi\) has residue in \(k_2\setminus k\).
After removal of the norm pullback, the leading coefficient of
\(\lambda\) has residue outside \(k_2\) if \(h_0>0\); for \(h_0=0\),
\(\lambda\) is regular tame. The test is the quadratic representation
with Weil parameter \(\Ind_{W_K}^{W_F}\eta\).
\item For the period-two type, the rank-two interior representation is
\[
 \Pi=\Pi_0\otimes(\xi\circ\det_K),\qquad
 r_0=\Sw(\Pi_0)\text{ odd},\qquad 0<r_0<2m,
 \qquad m=\Sw(\xi)>0,
\]
where \(\Pi_0\) is scalar-twist minimal and \(\xi\) has quadratic
leading residue. The quadratic test has label
\(\eta=\xi^{-1}\zeta\), with \(0\le h=\Sw(\zeta)<m\).
\end{enumerate}
\end{definition}

Write \(m=\Sw(\xi)\) and \(h=\Sw(\zeta)\). The residual
source datum is the character \(\lambda\) of Swan conductor \(h_0\)
for a quartic inducing field, and the minimal rank-two representation
\(\Pi_0\) of odd Swan conductor \(r_0\) for a period-two type.
Remark~\ref{tab:matched-unramified-tests} records the comparisons after
the common leading character has canceled.

\begin{remark}[Matching unramified quadratic tests]
\label{tab:matched-unramified-tests}
For the unramified quartic family, Theorem~\ref{thm:quartic-smaller-residual}
handles \(h\le h_0\) by absorbing the residual test character into
\(\lambda\). If \(h_0<h<m/2\), use
Theorems~\ref{thm:odd-half-break-comparison}
and~\ref{thm:even-strict-half-break-comparison} according to the
parity of \(m\) when \(h_0>0\), and
Corollary~\ref{cor:tame-strict-half-break-comparison} when \(h_0=0\).
If \(h_0<h\) and \(h_0\le m/2\le h\), interpolation of the finite
coefficient gives Theorem~\ref{thm:quartic-crossing-comparison}.
If \(m/2<h_0<h\), the midpoint sum gives
Corollary~\ref{cor:midpoint-local-comparison} for \(2h\ge m+h_0\),
whereas the rank-two functional equation gives
Theorem~\ref{thm:strict-short-comparison} for \(2h<m+h_0\).

For a period-two type, the residual Swan conductor \(r_0\) is odd,
so \(2h=r_0\) cannot occur. If \(2h<r_0<m\), the two parities of
\(m\) are covered by Propositions~\ref{prop:odd-order-two-adjacent}
and~\ref{prop:even-order-two-adjacent}. If \(2h<r_0\) and
\(m\le r_0<2m\), apply
Theorem~\ref{thm:period-two-below-minimal-comparison}.
If \(r_0<2h\), apply
Theorem~\ref{thm:period-two-full-defect-comparison}.
\end{remark}

Continue with the fields and bases of
\S\ref{sec:quartic-algebra}.  For $r=2,4$, let $N_r$ be
the upper unitriangular subgroup of $\GL_r(F)$ and put
$\mathsf K_j^{(r)}=1+T^jM_r(\OO_F)$.  Fix an integer $m=2\ell$,
$\ell\ge1$, and define the generic characters
\[
 \psi_{4,m}(n)=\psi_F(T^{-m}(n_{12}+n_{23}+n_{34})),
 \qquad
 \psi_{2,m}^{-}(n)=\psi_F(-T^{-m}n_{12}).
\]
Let $\pi_4$ and $\tau_2$ be representations of $\GL_4(F)$
and $\GL_2(F)$ on complex vector spaces $V_4$ and $V_2$.
Let $\ell_4:V_4\longrightarrow\C$ and
$\ell_2:V_2\longrightarrow\C$ be Whittaker functionals for
these two characters.  For $v_4\in V_4$ and $v_2\in V_2$, put
$W_4(g)=\ell_4(\pi_4(g)v_4)$ and
$W_2(g)=\ell_2(\tau_2(g)v_2)$.

Let $A$ be multiplication by $a$ in the basis $\mathcal E$.
The relation $a^2=n_X+p_Xa+\rho$ shows that its upper left
$2\times2$ block is $M_X$.

\begin{lemma}
\label{lem:Whittaker-invariances}
Suppose $v_4$ and $v_2$ transform under
$N_4\cap \mathsf K_\ell^{(4)}$ and $N_2\cap \mathsf K_\ell^{(2)}$
by $\psi_{4,m}$ and $\psi_{2,m}^{-}$, respectively.
Suppose further that, for $u\in \mathsf K_{\ell+1}^{(4)}$ and
$h\in \mathsf K_{\ell+1}^{(2)}$,
\[
 \pi_4(u)v_4=\psi_F(T^{-m}\tr(A(u-I_4)))v_4,
 \quad
 \tau_2(h)v_2=\psi_F(-T^{-m}\tr(M_X(h-I_2)))v_2.
\]
For any integer $s$, the function
\[
 \mathcal W_s(j)=W_4(P_s(j))W_2(j),\qquad j\in\GL_2(F),
\]
has the three invariances required by Lemma~\ref{lem:eliminate-transverse-diagonal} for \eqref{eq:transverse-invariance}.
\end{lemma}
\begin{proof}
For $n\in N_2(F)$ and $h\in\GL_2(F)$ one has
\[
 P_s(nj)=\diag(I_2,n)P_s(j),\qquad
 P_s(jh)=P_s(j)\diag(h,I_2).
\]
In the first formula the quartic Whittaker character uses its
$(3,4)$ entry, and cancels the quadratic left character.
For $h\in N_2(T^\ell\OO_F)$ the second formula uses the
$(1,2)$ entry and the assumed right characters cancel.
For $h\in \mathsf K_{\ell+1}^{(2)}$, its two ordinary trace
characters cancel because the upper left block of $A$ is
$M_X$.  These prove left $N_2(F)$, right
$N_2(T^\ell\OO_F)$, and right $\mathsf K_{\ell+1}^{(2)}$
invariance, respectively.
\end{proof}

The lemma assumes a vector satisfying its ordinary and generic character restrictions; it neither constructs such a vector in an inducing type nor identifies a vector obtained by another projection with $v_4$.

\subsubsection{Whittaker vectors for quartic and quadratic types}

\begin{definition}[Comparison characters]
\label{def:comparison-characters}
We use the fields and elements of Definition~\ref{def:quartic-field-data}.
Let $m>D$, and put $h=m-\delta$ and $h_0=m-D$.  Choose
quasi-characters
\[
 \lambda:L^\times\to\C^\times,\qquad
 \xi,\zeta:K^\times\to\C^\times
\]
of Swan conductors $h_0,m,h$, respectively, with restrictions
\begin{align*}
 \lambda(1+y)&=\psi_L(T^{-h_0}cy)
       &&\bigl(y\in T^{\lfloor h_0/2\rfloor+1}\OO_L\bigr),\\
 \xi(1+y)&=\psi_K(T^{-m}ty)
       &&\bigl(y\in T^{\lfloor m/2\rfloor+1}\OO_K\bigr),\\
 \zeta(1+y)&=\psi_K(T^{-h}vy)
       &&\bigl(y\in T^{\lfloor h/2\rfloor+1}\OO_K\bigr).
\end{align*}
Define
\begin{equation*}
 \Gamma=\lambda(\xi\circ\Nm_{L/K}),\qquad
 \eta=\xi^{-1}\zeta,\qquad
 \zeta_H=(\xi/\xi^\sigma)\zeta^\sigma,
\end{equation*}
where $\xi^\sigma(z)=\xi(z^\sigma)$.  All these quasi-characters
include their values on the uniformizer and on every unit quotient.
\end{definition}

\begin{lemma}
\label{lem:cross-norm-characters}
For the characters in Definition~\ref{def:comparison-characters}, one has
\begin{equation*}
 \lambda(e)^{-1}
 \zeta_H(\Nm_{L/K}e_H)^{-1}
 \zeta(\Nm_{L/K}e_L)^{-1}
       =\Gamma(e)^{-1}\eta(b_*)^{-1}.
\end{equation*}
\end{lemma}
\begin{proof}
Put $n_L=\Nm_{L/K}e_L$ and $n_H=\Nm_{L/K}e_H$ inside
this proof.  Proposition~\ref{prop:field-extraction} gives
$b_*=n_Ln_H^\sigma$, while
$\Nm_{L/K}e=n_Ln_H$.  Expanding the right side gives
\[
 \lambda(e)^{-1}\xi(n_Ln_H)^{-1}
       \xi(n_Ln_H^\sigma)\zeta(n_Ln_H^\sigma)^{-1},
\]
which is the left side by the definitions of $\Gamma$, $\eta$, and
$\zeta_H$.
\end{proof}

\begin{definition}[Quartic simple-character data]
\label{def:quartic-simple-character-data}
We use Definition~\ref{def:comparison-characters} and impose
\begin{equation*}
 \begin{gathered}
 (m,h,h_0)=(2\ell-1+\kappa,\ m-\delta,\ m-D),\\
 \kappa\in\{0,1\},\quad 1\le\delta<D,\quad\ell\ge D+1,
 \qquad b=\ell+\kappa.
 \end{gathered}
\end{equation*}
The two possible middle quotients are associated with $\xi$ and
the rank-two type for $\lambda$, respectively.  Their presence is determined by the parities of
$m$ and $h_0$.  No numerical conductor triple is needed to
construct their representations with their normalized generic vectors.

For $z\in K$, let $M_z^{(t)}$ be its multiplication matrix in the
basis $(1,t)$ of $K/F$, and write
$\operatorname{Mul}(\OO_K)=\{M_z^{(t)}:z\in\OO_K\}$.
The matrices $M_z$ in \eqref{eq:quadratic-multiplication} continue to
use the basis $(1,X)$.  We use the field-integral basis $(1,t,c,tc)$ and set
\[
 \mathfrak A=\End_{\OO_F}(\OO_L),\qquad
 \mathfrak B=\End_{\OO_K}(\OO_L),\qquad
 A_i=1+T^i\mathfrak A,\quad B_i=1+T^i\mathfrak B,
 \quad\beta=T^{-m}a.
\]
We use the companion basis $\mathcal E$ of
\eqref{eq:polynomial-basis}, and let $N_{\mathcal E}$ be its
upper unitriangular group.  Put
\[
 r_J=\ell-\left\lceil\frac{D-\kappa}{2}\right\rceil,
 \qquad r_H=\ell-\left\lfloor\frac{D-\kappa}{2}\right\rfloor,
 \qquad H^1=U_L^1B_{r_H}A_b,
 \quad J^1=U_L^1B_{r_J}A_\ell.
\]
The simple character has the values
\begin{align}
 \theta(u)&=\Gamma(u) &&(u\in U_L^1),\notag\\
 \theta(x)&=\xi(\det_Kx)\,
   \psi_K\bigl(T^{-h_0}\tr_K(c(x-I))\bigr)
       &&(x\in B_{r_H}),\notag\\
 \theta(x)&=\psi_F\bigl(\tr_F(\beta(x-I))\bigr)
       &&(x\in A_b).
 \label{eq:quartic-canonical-character}
\end{align}
Here $\xi\circ\det_K$ is retained.  The
overlap and invariance checks are proved in
Theorem~\ref{thm:uniform-canonical-vectors}.
\end{definition}

\begin{lemma}[Compatibility of the companion flag]
\label{lem:quartic-fixed-flag}
On $N_{\mathcal E}\cap H^1$ the character $\theta$ equals
\[
 \psi_N(n)
   =\psi_F\bigl(T^{-m}(n_{12}+n_{23}+n_{34})\bigr).
\]
In the field-integral block chart, such an $n-I$ has diagonal
blocks in $T^bM_2(\OO_F)$ and lower block in
$T^{b+D}M_2(\OO_F)$.  For $N_{\mathcal E}\cap J^1$ the two block bounds are $\ell$ and $\ell+D$, respectively.
\end{lemma}

\begin{proof}
Write $n=l x y$, with $l\in U_L^1$, $x\in B_{r_H}$,
and $y\in A_b$.  Since $n(1)=1$, the field factor belongs
to $U_L^{r_H}$ and can be absorbed into $x$.
For $M=n-I$, its zero first column gives
\[
 \begin{gathered}
 M_{11},M_{21}\in T^bM_2(\OO_F),\qquad
 M_{12}\in T^{r_H}M_2(\OO_F),\\
 C:=M_{22}=M_w^{(t)}+T^bE_{\mathrm{err}},\qquad w\in T^{r_H}\OO_K.
 \end{gathered}
\]
The relation $M(a)\in F\cdot1$ gives
$M_{21}e_2=-T^DCe_1$.  On $L/(F\cdot1)$ the induced
nilpotent operator has the block form
\[
 \begin{pmatrix}\alpha_{\mathrm{blk}}&\mathbf u\\\mathbf v&C\end{pmatrix},\qquad
 \alpha_{\mathrm{blk}}\in T^b\OO_F,\quad \mathbf u\in T^{r_H}\OO_F^{1\times2},
 \quad\mathbf v\in T^{D+r_H}\OO_F^2.
\]
Its trace gives $\tr C=-\alpha_{\mathrm{blk}}$, so
$w=s+T^bw'$ with $s\in F$.
Its quadratic coefficient gives
\[
 \det C=\alpha_{\mathrm{blk}}\tr C+\mathbf u\mathbf v
   \in T^{\min(2b,D+2r_H)}\OO_F
   \subseteq T^{2b-1}\OO_F.
\]
If $v_F(s)<b$, the leading determinant term would have
valuation $2v_F(s)\le2b-2$, a contradiction.  Thus
$C\in T^bM_2(\OO_F)$, and the lower block has depth
$b+D$.  Replacing $(b,r_H)$ by $(\ell,r_J)$ gives the
second assertion, because $D+2r_J\ge2\ell-1$.

Choose $z\in T^{r_H}\OO_K$ with
$M_{12}\equiv M_z^{(t)}\pmod{T^b}$, and factor
\[
 n=\left(I+\begin{pmatrix}0&M_z^{(t)}\\0&0\end{pmatrix}\right)y_0,
 \qquad y_0\in A_b.
\]
The first factor has determinant one over $K$.  Its product
with $y_0-I$ has diagonal depth at least $r_H+b+D$ and
upper depth at least $r_H+b$.  After pairing with
$\beta$, both have positive valuation: the first uses
$r_H+b+D>m$, and the second uses
$r_H+b>h_0$.  Hence
$\theta(n)=\psi_F(\tr_F(\beta(n-I)))$.
In companion coordinates the three subdiagonal entries of
$a$ are one and all entries below them vanish.  This trace
is precisely the stated generic character.
\end{proof}

\begin{definition}[Canonical companion vector]

The canonical maximal-type theorem gives
$\pi_\Gamma=\cInd_{J}^{\GL_4(F)}\Lambda_\Gamma$,
where $J=L^\times J^1$.  The extension satisfies
\[
 \Lambda_\Gamma(z_{\mathrm{res}})=\Gamma(z_{\mathrm{res}})\mathsf S_\Gamma(z_{\mathrm{res}})
 \quad(z_{\mathrm{res}}\in\mu_L),\qquad
 \det\mathsf S_\Gamma(z_{\mathrm{res}})=1,\qquad
 \Lambda_\Gamma(TI_4)=-\Gamma(T)I.
\]
We apply the local intertwining and irreducibility theorem for
this compact induction \cite{BK}; its specification is
separate from any identification by the rank-four
correspondence.

Let $U=N_{\mathcal E}\cap J$.  The flag lemma identifies the
central character on $U\cap H^1$.  Choose a type vector and functional
$(v_{\mathrm{type}},\ell_\Lambda)$ on the generic lines, normalized by
$\ell_\Lambda(v_{\mathrm{type}})=1$.  The induced Whittaker functional is
\begin{equation*}
 \ell_4(f)=\int_{U\backslash N_{\mathcal E}}
  \psi_N(n)^{-1}\ell_\Lambda(f(n))\,dn,
 \qquad\vol(U)=1.
\end{equation*}
This is a finite sum on compactly induced vectors.  The
generic functional and vector lines in the type will be
computed below. The normalization fixes their pairing.

For the canonical companion vector put
$\mathfrak A_{\mathrm c}=\End_{\OO_F}(\OO_F[a])$,
$K_{\mathrm c}=1+T^b\mathfrak A_{\mathrm c}$, and let
$E_{\mathrm c}$ be its probability projector with character
$x\mapsto\psi_F(\tr_F(\beta(x-I)))$.
For even $m$, on its ordinary eigenspace define
\[
 \mathsf D_4(Y)=
 \psi_F(-T^{-\ell}\tr(a\widetilde Y))
       \pi_\Gamma(1+T^\ell\widetilde Y),\qquad
 E_N=q^{-6}\sum_{Y\in\mathfrak n_4(k)}\mathsf D_4(Y).
\]
The lifts and matrices in this formula use the companion
chart.  Ordinary equivariance makes the operator independent
of the lift; the cocycle vanishes on strictly upper
triangular matrices.  Define
$v_4=E_NE_{\mathrm c}v_{\mathrm{type}}$ for even $m$, and
$v_4=E_{\mathrm c}v_{\mathrm{type}}$ for odd $m$.
\end{definition}

\begin{lemma}[Independence of the test polynomial]
\label{lem:companion-vector-independence}
Let \(L/F\) be quartic, let \(a\in\OO_L\) generate \(L/F\), and
fix a quartic type with ordinary coefficient \(T^{-m}a\), together
with its initial vector and Whittaker functional. The ordinary and
generic probability projectors in the bases
\((1,a,g(a),ag(a))\) are independent of the monic quadratic
polynomial \(g\in\OO_F[Z]\). Hence their projected vector is
independent of \(g\).
\end{lemma}
\begin{proof}
Write $\pi$ for the representation, $\ell_4$ for the fixed
Whittaker functional, and $\mathcal E=(1,a,a^2,a^3)$.
Relative to $\mathcal E$ each such basis has an integral
upper unitriangular transition matrix.  It spans the same order
$\OO_F[a]$ and gives the same complete flag.
Conjugation by an upper unitriangular matrix preserves the
abelianization character of its unipotent group.  Thus the character
in the equivariance relation
$\ell_4\pi(n)=\psi_N(n)\ell_4$, $n\in N_{\mathcal E}$,
is unchanged.  The groups
$1+T^i\End_{\OO_F}(\OO_F[a])$ and their trace
characters with coefficient $T^{-m}a$ are intrinsic.
All groups and characters in the probability projectors are
therefore identical.  Fixing the initial pointed vector and functional once gives
the same projected vector for every test polynomial.
\end{proof}

\begin{theorem}[Uniform canonical vectors]
\label{thm:uniform-canonical-vectors}
Let $F=k((T))$ have characteristic two, and let the quasi-characters
and groups satisfy Definition~\ref{def:quartic-simple-character-data};
in particular, $1\le\delta<D$ and $\ell\ge D+1$.  These groups
carry the canonical type with unit quasi-character $\Gamma$, a unique
determinant-one residue extension,
and central scalar $\Lambda_\Gamma(TI_4)=-\Gamma(T)I$.
In the companion lattice $\OO_F[a]$, the ordinary and generic probability projectors defining the
canonical companion vector give a vector $v_4$ with
$W_4(1)=1$, ordinary character
$\psi_F(\tr(T^{-m}a({\varkappa}-I)))$ on $\mathsf K_b^{(4)}$,
and the prescribed right generic character on $N_4\cap \mathsf K_\ell^{(4)}$.
Its final averaging quotient is
\begin{equation}
 \mathcal R=
 \frac{T^{\ell-D}M_2(\OO_F)}
 {T^\ell M_2(\OO_F)+T^{r_J}\operatorname{Mul}(\OO_K)},
 \qquad
 |\mathcal R|=q^N,\quad
 N=2D+2\left\lfloor\frac{D+\kappa}{2}\right\rfloor.
 \label{eq:uniform-canonical-quotient}
\end{equation}
The vector retains the principal-polynomial character
$\Gamma$.  For unit initial type vector its norm is $q^{-N/2}$
after an unramified twist making the representation unitary.
\end{theorem}

\begin{proof}
We use the canonical rank-two type for $\lambda$ over $K$,
tensored with the quasi-character $\xi\circ\det_K$.
Two extensions of the irreducible Heisenberg representation to the
cyclic residue group differ by a quasi-character.  The determinant-one
condition determines this twist uniquely, since the residue group has
odd order and the Heisenberg dimension is a power of two.
The middle quotient of the rank-two type for $\lambda$ occurs precisely when $h_0$ is even:
then $r_H=r_J+1$, the quotient is $M_2(k_2)/k_4$, of
dimension four over $k$, and its Heisenberg representation
has dimension $q^2$.  When $h_0$ is odd, this rank-two type
is a character.  On $A_b$ use the ordinary trace character
with coefficient $\beta=T^{-m}a$.
The determinant errors on overlaps have depth $2b>m$;
invariance of the rank-two type for $\lambda$ follows from
\[
 \ell+r_J-h_0
 =\left\lfloor\frac{D-\kappa}{2}\right\rfloor+1>0.
\]
If $\kappa=0$, this constructs the entire type.
If $\kappa=1$, retain the upper quotient
$M_4(k)/M_2(k_2)$ at depth $\ell$, with its complete
$\xi$ refinement; its representation has dimension $q^4$.

When both quotients occur, $D$ is even and
$r_J=\ell-D/2$.  Their actions on the type space commute.  Indeed, the
leading $t$-trace of $[B_{r_J},A_\ell]$ is zero because
$t$ is central over $K$; the $c$-trace has valuation at
least $D/2>0$, and the further $t$-terms have valuation
at least $\ell-D>0$.  Thus the tensor product retains
the central characters.
For the tensor of generic vectors, the only potentially critical
flag correction has depth $2r_J+D=2\ell$ and trace
\[
 \tr(tB[S,B])=0,
 \qquad B^2=0,\quad [B,t]=0.
\]
All other mixed errors have positive trace valuation.
The determinant-one odd residue-torus action fixes the tensor
identification, together with the prescribed field label.

Lemma~\ref{lem:quartic-fixed-flag} gives the required
flag compatibility at both depths.  We compute the rank of the generic projector in the type.
Put \(U=N_{\mathcal E}\cap J\). An element of \(U\) has
unit determinant and fixes \(1\), so its field multiplier
is a unit reducing to one. Thus \(U\subset J^1\).
Its image in \(J^1/H^1\) is isotropic since on \(U\cap H^1\)
the central character extends to \(\psi_N\) on \(U\).
We give a lower bound for the size of this image.

Use the integral shear
\(L_D=\left(\begin{smallmatrix}I&0\\T^DE_{12}&I\end{smallmatrix}\right)\),
taking the first block onto the plane spanned by \(1,a\).
In these coordinates the flag unipotents have arbitrary
upper block and a unipotent fixing a flag line on each
diagonal block. If \(\kappa=1\), the image of
\(N_{\mathcal E}\cap A_\ell\) in the upper middle quotient
has dimension four over \(k\). Indeed
\(A_\ell\cap H^1=B_\ell A_b\), and the shear is trivial
modulo \(T\). The arbitrary upper block gives dimension two
modulo the multipliers by \(k_2\). Each diagonal block
contributes one further dimension, since its integral flag
line has a primitive generator and no nonzero nilpotent is
a field multiplier.

If \(r_H=r_J+1\), the sheared upper blocks
\(L_D n_+(T^{r_J}M_z^{(t)})L_D^{-1}\), \(z\in\OO_K\),
give another \(q^2\) classes modulo \(H^1 A_\ell\).
Indeed \(r_J<\ell\) and the shear errors have depth
\(D+r_J\ge\ell\). At grade \(r_J\) a nonzero upper block
of this form is nilpotent, whereas the only possible term
of that grade in \(H^1 A_\ell\) for an element congruent
to one to that depth is a field multiplier from \(k_4\).

The product of these sizes, taking one for an absent
quotient, equals \(\dim\Lambda_\Gamma=[J^1:H^1]^{1/2}\).
Isotropy therefore gives equality. In the probability
projector for \(\psi_N|_U\), every nonidentity displacement
has trace zero by the nondegenerate commutator pairing,
and on \(U\cap H^1\) the two characters cancel. Hence the
trace is one. This proves both line assertions and the
nonzero pairing inside the type. To identify the lower middle character when present, write
\(R=M_z^{(t)}\), \(v_K(z)\ge r_J\), and
\(L_D n_+(R)L_D^{-1}=n_+(R)(1+Y)\).
Then \(Y\) has depth at least \(D+r_J\ge b\) and its lower
block has depth at least \(2D+r_J\). In the trace against
\(\beta\) the cross term \((n_+(R)-1)Y\) has valuation at least
\[
 \min(2D+2r_J-m,D+2r_J-h_0)=D
\]
since \(2r_J=h_0\). Removing the ordinary factor therefore
leaves precisely \(\psi_K(T^{-h_0}z)\) on the upper
\(K\)-root. The upper middle condition here is in the
field-integral lattice.
The projector \(E_N\) in the companion lattice is applied
only after \(E_{\mathrm c}\).

We give the coset calculation for the two projectors.
Write \(K_j=1+T^j\mathfrak A_{\rm c}\) and
\(C=(N_{\mathcal E}\cap K_\ell)K_b\).
The product of the projectors is the probability projector
on \(C\) with character \(k\mapsto\psi_F(\tr_F(\beta(k-I)))\).
Indeed \(\ell+b>m\), and a product of two strictly upper
increments has zero pairing with the companion matrix.
For even \(m\) the remaining quotient of the unipotent group
is exactly the one in \(E_N\).

By Proposition~\ref{prop:polynomial-order} the companion
lattice in the sheared coordinates is
\(\OO_K\oplus T^D\OO_K\).
Thus \(n_R=L_D n_+(R)L_D^{-1}\) belongs to
\(N_{\mathcal E}\cap K_\ell\) for
\(R\in T^{\ell-D}M_2(\OO_F)\).
It belongs to \(J\) precisely for
\[
 R\in T^\ell M_2(\OO_F)+T^{r_J}\operatorname{Mul}(\OO_K).
\]
Indeed \(n_R\) fixes \(1\), so a field factor in \(J\)
can be absorbed in \(B_{r_J}\). Its upper block must
therefore be a multiplier modulo \(T^\ell\), of order at
least \(r_J\). Conversely the other changes introduced by
the shear have depth at least \(D+r_J\ge\ell\).

In the sheared coordinates an element of \(C\) has upper
block \(R\) of depth \(\ell-D\) or greater, lower block of
depth at least \(b+D\), and diagonal blocks congruent to
the identity modulo \(T^\ell\). Removing \(n_R\) on the
left leaves upper depth at least \(2\ell-D\ge b\).
Modulo \(K_b\) the diagonal blocks are those of a flag
unipotent in \(N_{\mathcal E}\cap K_\ell\), since the
initial unipotent in the definition of \(C\) preserves
the first block. Its block diagonal part still preserves
the flag and acts trivially on successive quotients.
This part lies in \(A_\ell\cap N_{\mathcal E}\), and
after removing it the remainder belongs to \(A_b\cap K_b\)
by the block bounds. Both therefore act on the initial
vector by the prescribed character. The same holds for
\(n_R\) in the displayed denominator by genericity.

Consequently the projected vector is the average of
\(\psi_N(n_R)^{-1}\pi_\Gamma(n_R)v_{\rm type}\)
over \eqref{eq:uniform-canonical-quotient}. The exponent of
the index is \(4D-2(\ell-r_J)=N\), with \(N-4\kappa\)
for the ordinary average alone. Distinct representatives
have disjoint induced supports, giving norm \(q^{-N/2}\).
Every weighted summand has Whittaker value one at the
identity by left equivariance and the initial pairing.

Finally, units of $1+T\OO_F[a]$ commute with $a$ and
normalize the ordinary group and character.  On the ordinary
eigenspace their conjugation fixes every normalized upper
middle class: they are the identity modulo $T$, and the lift
errors have depth at least $2\ell+1>m$.
Both projectors preserve their character $\Gamma$.
Lemma~\ref{lem:companion-vector-independence} makes this canonical
vector independent of the subsequent choice of test polynomial.
\end{proof}

\subsubsection{Finite Heisenberg coefficients}

\begin{definition}[Upper middle model]
Assume $m=2\ell$.  The upper quotient is independent
of the Swan conductor of $\lambda$.  The only required finite operator
identity is the following contraction of its two diagonal
planes.  Put $e_0=\bar e=\bar {p_t}\,\bar v$,
$\rho_0=e_0/e_0^\sigma$, and
$\Psi_K=\Psi\circ\Tr_{k_2/k}$.
The refinement is
\[
 R_\xi(x)=\psi_K(-T^{-\ell}t\widetilde x)
                      \xi(1+T^\ell\widetilde x),\qquad x\in k_2.
\]
We use coefficient-field lifts and the determinant-one
residue action throughout.

The semilinear operators $\mathsf D_\xi(a)$, $a\in k_2$, of the quadratic finite model satisfy
\[
 \mathsf D_\xi(a)\mathsf D_\xi(b)
   =\Psi_K(\bar t\,a b^\sigma)\mathsf D_\xi(a+b).
\]
Its dimension is $q$, its central refinement is $R_\xi$, and
its unit generic vector $v_\xi$ is characterized by
$\mathsf D_\xi(b)v_\xi=R_\xi(b)^{-1}v_\xi$ for $b\in k$.
Let $\ell_\xi$ be the Hermitian dual of $v_\xi$, with the
Hermitian form linear in its first variable.
For $g\in k_2^\times$, let $\mathsf S_\xi(g)$ be the
determinant-one operator implementing
$a\mapsto(g/g^\sigma)a$, and put
$B_\xi(g)=\ell_\xi\mathsf S_\xi(g)v_\xi$.
The central refinement and this determinant condition specify
the finite operator, including its scalar.
\end{definition}

\begin{lemma}[The two diagonal middle planes]
\label{lem:quartic-residue-contraction}
On the canonical quartic generic line the residue operator
for $g\in k_2^\times$ is the tensor product of two copies of
$\mathsf S_\xi(g)$ and an operator fixing the remaining generic
factor.  The quadratic model for $\eta=\xi^{-1}\zeta$ is the
complex conjugate model:
\[
 B_\eta(g)=\overline{B_\xi(g)},\qquad
 |B_\xi(g)|^2=
 \begin{cases}1,&g\in k^\times,\\q^{-1},&g\notin k^\times.
 \end{cases}
\]
If $g=e_0^{-1}$ and $\omega_{\xi,\mathrm{mid}}(a)=\Psi_K(\bar t\,a a^\sigma)$,
then
\begin{equation}
 \frac1q\sum_{a\in k_2}\omega_{\xi,\mathrm{mid}}(a)
   \ell_\xi \mathsf D_\xi(a)\mathsf S_\xi(g)v_\xi\,
   \ell_\xi \mathsf D_\xi(\rho_0^{-1}a)\mathsf S_\xi(g)v_\xi
       =B_\xi(g^2).
 \label{eq:quartic-tight-frame}
\end{equation}
\end{lemma}

\begin{proof}
In the field-integral $K$-basis $(1,c)$, write a residue
endomorphism as $X+Y\sigma$, with $X,Y\in M_2(k_2)$.
The normalized canonical middle cocycle on the semilinear
part is
$\Psi_K(\bar t\,\tr_2(YZ^\sigma))$.
It splits into two diagonal planes and one off-diagonal
hyperbolic space.  On a $K$-linear diagonal matrix
$\diag(z_1,z_2)$ the central scalar is exactly
$R_\xi(z_1)R_\xi(z_2)$, by the determinant formula
\eqref{eq:quartic-canonical-character}.
There is no additional scalar between a $K$-linear and a
semilinear term, since a semilinear endomorphism of $k_2$
has trace zero over $k$.

The image of the fixed companion upper-unipotent group in
the canonical symplectic quotient consists of upper
semilinear matrices whose two diagonal coefficients lie in
$k$.  The diagonal generic characters are $R_\xi^{-1}$,
and the upper off-diagonal character is trivial.
Indeed both flag lines reduce to the scalar line in
the sheared blocks of Theorem~\ref{thm:uniform-canonical-vectors}.
For the second use the monic polynomial
$g_t(Z)=(Z-t)(Z-t^\sigma)$ in the same flag. Modulo the
first block, $T^{-D}g_t(a)=p_t c+T^D c^2$ has second
coordinate reducing to $\bar p_t\in k^\times$.
Thus both diagonal directions use
$E_{12}=(1+\sigma)/\bar {p_t}$ on $k_2$.
For a flag lift in $A_\ell$, division by the linear
trace phase removes its generic character exactly, so these
directions give the asserted central and semilinear characters.  Multiplication by $g$ scales each
semilinear entry by $g/g^\sigma$.  On the hyperbolic factor
it is the corresponding permutation operator; it fixes the
generic delta vector and has determinant one, since all
permutation cycles have odd order.  The tensor product
therefore has determinant one and implements the finite action.  The determinant-one uniqueness proved in
Theorem~\ref{thm:uniform-canonical-vectors} identifies it with the
canonical residue operator.

The identity $R_\eta=R_\xi^{-1}$ identifies the quadratic model with its generic vector with the complex conjugate model.
Determinant-one uniqueness gives the asserted duality.
If $g\notin k^\times$, the generic line and its translate
correspond to transverse $k$-lines in a symplectic plane.
Taking the trace of their rank-one projectors gives
$|B_\xi(g)|^2=q^{-1}$; for scalar $g$ the operator is the
identity.

Finally $\mathsf D_\xi(a)^*=\omega_{\xi,\mathrm{mid}}(a)\mathsf D_\xi(a)$, and
$\{\mathsf D_\xi(a)^*v_\xi:a\in k_2\}$ is a tight frame of constant
$q$.  Covariance gives
$\mathsf D_\xi(\rho_0^{-1}a)\mathsf S_\xi(g)=\mathsf S_\xi(g)\mathsf D_\xi(a)$.
Inserting this frame between the two copies of
$\mathsf S_\xi(g)$ proves \eqref{eq:quartic-tight-frame}, with
the displayed phase and no unspecified scalar.
\end{proof}

\subsection{Canonical vectors at integral depth}

\begin{definition}[Quartic representations of integral depth]
\label{def:integral-quartic-pairs}
Let $F=k((T))$ have characteristic two, and let $K/F$ be the
unramified quadratic extension, with residue field $k_2$.
For an integer $m\ge0$, a canonical quartic pair of integral depth
$m$ is a pair $(\pi,\Sigma_\pi)$ of one of the following forms.
\begin{enumerate}
\item Let $L/F$ be unramified of degree four, and let $\Gamma$ be a
regular quasi-character of $L^\times$ of Swan conductor $m$.
If $m>0$, assume that its leading residue is outside $k$. Set
\[
 \pi=\pi_\Gamma,\qquad
 \Sigma_\pi=\Ind_{W_L}^{W_F}\Gamma.
\]
\item Suppose $m>0$. Let $\Pi_0$ be a scalar-twist minimal
supercuspidal representation of $\GL_2(K)$ whose Swan conductor
$r_0$ is odd and satisfies $0<r_0<2m$. Let $\xi$ be a
quasi-character of $K^\times$ of Swan conductor $m$ and leading
residue in $k_2\setminus k$. Put
\[
 \Pi=\Pi_0\otimes(\xi\circ\det_K).
\]
Let $\pi$ be the algebraic induction of $\Pi$, and set
\[
 \Sigma_\pi=\Ind_{W_K}^{W_F}\rec_{2,K}(\Pi).
\]
\end{enumerate}
\end{definition}

All matrix groups below are written in the indicated companion basis.
We use \(\mathsf K_i^{(r)}=1+T^iM_r(\OO_F)\) for \(i\ge1\),
\(\mathsf K_0^{(r)}=\GL_r(\OO_F)\),
\(\psi_m(x)=\psi_F(T^{-m}x)\), and
\(\psi_N(n)=\psi_m(\sum_{i=1}^{r-1}n_{i,i+1})\) in rank \(r\).

\begin{lemma}[A normalized action on the upper finite representation]
\label{lem:upper-gl2-action}
The action of \(\GL_2(k_2)\) on the canonical semilinear Heisenberg representation admits the determinant-one normalization on odd residue tori. The long Weyl element acts by the flip on the diagonal factors and by the normalized Fourier transform on the off-diagonal factor. Upper unipotent elements fix the upper-semilinear invariant subspace pointwise.
\end{lemma}

\begin{proof}
Let \(k_2/k\) be quadratic of characteristic two, let \(c_0\in k_2\setminus k\), and put \(p_0=c_0+c_0^\sigma\in k^\times\). On
\[
 V=M_2(k_2)\sigma
\]
use normalized operators satisfying
\begin{equation}
\mathsf D(Z)\mathsf D(W)
  =\Psi_K\bigl(c_0\tr(ZW^\sigma)\bigr)
             \mathsf D(Z+W).
\label{eq:absorbed-12}
\end{equation}
Its irreducible Heisenberg representation \(\mathcal H\) has dimension \(q^4\). There is an implementing representation \(\Omega\) of \(\GL_2(k_2)\), normalized on odd residue tori by determinant one, with
\begin{equation}
\Omega(g)\mathsf D(Z)\Omega(g)^{-1}
   =\mathsf D\bigl(gZ(g^\sigma)^{-1}\bigr).
\label{eq:absorbed-13}
\end{equation}
Decompose
\(\mathcal H=H_1\otimes H_2\otimes H_{12}\), of respective dimensions \(q,q,q^2\), according to the two diagonal semilinear planes and the upper/lower semilinear pair. With the two diagonal factors identified,
\begin{equation}
\Omega(w_2)=\operatorname{Flip}\otimes\mathcal F,
 \qquad
 \mathcal F(a,d)=q^{-1}\Psi_K(p_0 a d^\sigma).
\label{eq:absorbed-14}
\end{equation}
Let \(f\) be the unit upper-fixed vector in \(H_{12}\). Then
\begin{equation}
 f^*\mathcal Ff=q^{-1},\qquad \Omega(n(z))=I,
 \label{eq:absorbed-15}
\end{equation}
where the second identity holds on the upper-semilinear-fixed space.
For \(a\in k_2^\times\),
\begin{equation}
\Omega(\diag(a,1))
  =\mathsf S_a\otimes I\otimes U_a,
 \qquad U_af=f,
\label{eq:absorbed-16}
\end{equation}
where \(\mathsf S_a\) is the determinant-one implementation on the first diagonal plane and \(U_a\) is the coordinate permutation on \(H_{12}\).

The commutator pairing from \eqref{eq:absorbed-12} is nondegenerate: its radical would be a semilinear endomorphism commuting in trace pairing with every semilinear endomorphism, and the coefficient \(c_0+c_0^\sigma\) is nonzero. Its dimension over \(k\) is eight, giving representation dimension \(q^4\).

For an explicit implementation, put \(X'=Zw_2\). For \(g\in\SL_2(k_2)\), the action in \eqref{eq:absorbed-13} becomes
\(X'\mapsto gX'g^*\), with star the conjugate transpose. The Hermitian matrices \(\mathcal L\), and \(\alpha_{\mathrm{Lag}}\mathcal L\) for \(\alpha_{\mathrm{Lag}}\notin k\), are transverse invariant Lagrangians. On \(\mathcal L\), multiplication of the two-by-two entries shows that \(\tr(ZW^\sigma)\) is the polarization of \(\det X'\). Its scalar splitting is \(\Psi(p_0\det X')\); on \(\alpha_{\mathrm{Lag}}\mathcal L\) the splitting is \(\Psi(p_0N(\alpha_{\mathrm{Lag}})\det X')\). Both are preserved by \(\SL_2(k_2)\). The permutation action on the \(q^4\) Hermitian matrices is consequently an exact implementation of the whole group. Its determinant is one, since \(\SL_2(k_2)\) is perfect for \(|k_2|\ge4\).

Every determinant in \(k_2^\times\) has a unique square root; hence \(\GL_2(k_2)\) is the direct product of this special linear group and the odd scalar torus. Choose the unique determinant-one implementation of that torus. Uniqueness follows because two implementations differ by a scalar character and \(q^4\) is coprime to the torus order. It commutes with the special linear action: their scalar commutators would be characters of a perfect group. This constructs \(\Omega\) and fixes its restriction to every odd torus, exactly as in the canonical type.

Conjugation by \(w_2\) interchanges the diagonal planes and exchanges the two off-diagonal Lagrangians, so it is a scalar times the right side of \eqref{eq:absorbed-14}. That scalar is fixed by trace. In the Hermitian model, \(w_2\) fixes the matrices with equal diagonals and off-diagonal entry in \(k\), of which there are \(q^2\). The flip has trace \(q\); the Fourier operator has trace \(q\), because \(a a^\sigma\in k\) and \(\Psi_K(p_0aa^\sigma)=1\). Both sides therefore have trace \(q^2\), proving the positive scalar in \eqref{eq:absorbed-14}.

In Hermitian coordinates \(X'=\left(\begin{smallmatrix}a&z\\z^\sigma&d\end{smallmatrix}\right)\), the upper-fixed functions are independent of \(a\) and supported on \(d=0\). The matrix \(n(z_0)\) fixes the remaining coordinate there and translates only \(a\); thus it acts as the identity. The Fourier entry between the unit upper-fixed vector and itself is \(q^{-1}\). Finally the diagonal action in \eqref{eq:absorbed-16} implements \eqref{eq:absorbed-13}, fixes \(f\), and has determinant one: the permutation has odd order. Determinant-one uniqueness identifies it with \(\Omega\).
\end{proof}

\begin{lemma}[Normalization by a trace quotient]
\label{lem:rev-found-trace-quotient}
Let \(K/F\) be unramified quadratic in residue characteristic two.
Let \(\kappa^0\) and \(\kappa_K^0\) be the paired normalized Heisenberg extensions used in algebraic induction \cite[\S\S3.6,5.7]{BH14}. Suppose that the
interior Heisenberg representation is one-dimensional. For a regular
residue unit \(\zeta\in\mu_K\) and \(h\in {}_pJ_K(T)\), one has
\[
 \kappa_K^0(h)=
 \frac{\tr\kappa^0(\zeta h)}
      {\tr\kappa^0(\zeta)} .
\]
Here \({}_pJ_K(T)\) is the subgroup defined in
\cite[\S5.5]{BH14}, and \(T\) is the chosen prime element of \(F\).
\end{lemma}

\begin{proof}
Apply \cite[\S5.6, Lemma~3, equation (5.6.1)]{BH14} first at \(h\)
and then at \(1\), with the same \(\zeta\). The identity at \(1\) has
left side one, so its right side is nonzero. Dividing cancels the two
symplectic factors and gives the asserted equality.
\end{proof}

\begin{proposition}[The Fourier and interchange signs]
\label{prop:rev-found-normalizer-sign}
For the positive-integral-depth period-two type with
\(r_0<2m\), the normalized semilinear operator at a ramified
uniformizer has scalar \(-1\) relative to the Fourier model at odd
\(m\) and relative to interchange of the two planes at even \(m\).
The normalization is relative to the interior field character.
\end{proposition}

\begin{proof}
Write \(k_2/k\) for the quadratic residue extension, \(\sigma\) for
its nonidentity automorphism, and \(L=\ker N_{k_2/k}\).
Let \(\varpi\) be the ramified uniformizer in the companion matrix
and \(n=\overline{N(\varpi)/T}\in k_2^\times\). Put
\(h=n^{-1/2}\varpi\), using the constant lift. The quadratic
equation of \(\varpi\) gives \(h^2/T\in U_P^1\), where \(P\) is
the parameter field. Consequently \(h\in{}_pJ_K(T)\) by
\cite[\S5.5]{BH14}. Choose \(\zeta\) generating \(k_2^\times\);
then \(a=\zeta/\zeta^\sigma\) generates \(L\). In these
period-two models the interior Heisenberg representation is a
character, and the relative factor on \(h\) is obtained by dividing
the upper operator by its interior scalar. For this relative operator,
Lemma~\ref{lem:rev-found-trace-quotient} requires that the traces
at \(\zeta h\) and at \(\zeta\) agree. The tame factors on \(h\) are equal by the algebraic-induction formulas of \cite[\S\S3.6,5.7]{BH14}:
here the parameter field contains \(K\) and the residue multiplicity
of the type is one.

First suppose \(m\) is odd. In the model on functions on \(k_2\)
the residue unit with quotient \(a\) acts by
\(S_a f(v)=f(a^{-1}v)\), of trace one. The pointed action of
\(\varpi\) on the two Lagrangians is implemented, up to scalar, by
\(S_n\mathcal F_c\), where \(c=\overline{t+t^\sigma}\in k^\times\) and
\[
 \mathcal F_c f(v)=q^{-1}\sum_{w\in k_2}
       \Psi\!\left(\Tr_{k_2/k}(c v w^\sigma)\right)f(w).
\]
This intertwining assertion uses the cocycle
\(\Psi(\Tr_{k_2/k}(\bar t(xz'^\sigma+zx'^\sigma)))\)
on the two Lagrangians. Their restrictions are trivial, so the action
on their translation and character operators determines the intertwiner
up to scalar. Multiplication by \(n^{-1/2}\) changes \(S_n\) to
\(S_b\), where
\(b=n(n^{-1/2}/(n^{-1/2})^\sigma)=N_{k_2/k}(n)^{1/2}\in k^\times\).
The trace of the candidate operator at \(\zeta h\) is
\[
 \tr(S_{ab}\mathcal F_c)
   =q^{-1}\sum_{v\in k_2}
     \Psi\!\left(\Tr_{k_2/k}(c/(ab))\,N_{k_2/k}(v)\right)
   =-1 .
\]
Indeed \(L\cap k^\times=\{1\}\), and in characteristic two the
kernel of the quadratic residue trace is \(k\).
Thus the coefficient of the norm is nonzero. Each nonzero norm
fiber has \(q+1\) elements, giving \(q^{-1}(1-(q+1))=-1\).
The relative scalar on \(h\) is therefore \(-1\), and restoring
the residue action gives \(-S_n\mathcal F_c\) at \(\varpi\).

For even \(m\), let \(V\) be one of the two \(q\)-dimensional
planes and \(A(a)\) its determinant-one torus operator. Its weights
on \(L\) are the nontrivial characters, each once. Indeed the
conjugation action on its Weyl operators has a unique fixed index
for each \(a\ne1\), hence \(|\tr A(a)|^2=1\).
Lemma~\ref{rev-omitted-weight} identifies the omitted character with the trivial character. Thus \(\tr A(a)=\tr A(a^2)=-1\).
In the pointed plane identification the normalized \(h\) interchanges
the two factors: division by \(n^{1/2}\) removes the common residue
operator from the two copies. At \(\zeta\) the action on
\(V\otimes V\) has trace \((\tr A(a))^2=1\), whereas
\[
 \tr\bigl((A(a)\otimes A(a))\operatorname{Flip}\bigr)
    =\tr(A(a)^2)=-1 .
\]
The trace quotient fixes the coefficient of interchange at \(-1\).
Multiplication back by \(n^{1/2}\) restores the two residue operators.
Both computations apply also to \(q=2\).
\end{proof}

\begin{lemma}[Companion vectors for unramified quartic types]
\label{lem:integral-unramified-companion-vector}
Let \(\pi_\Gamma\) be the first family of
Definition~\ref{def:integral-quartic-pairs}, with \(m>0\), and put
\(\ell=\lceil m/2\rceil\), \(b=\lfloor m/2\rfloor+1\).
Choose a regular ordinary coefficient \(\beta\) and set \(a=T^m\beta\).
In a companion basis for \(a\), there is a
Whittaker vector \(W_4\), of value one at the identity, with ordinary
right character \(\psi_m(\tr(M_a(h-I)))\) on
\(\mathsf K_b^{(4)}\) and the generic right character on
\(N_4\cap\mathsf K_\ell^{(4)}\).
It retains the right field character \(\Gamma\) on
\(1+T\OO_F[a]\).
\end{lemma}
\begin{proof}
For degree-four leading residue use the maximal unramified type:
at odd \(m\) its inducing representation is a character, and at
even \(m\) use its Heisenberg representation and generic probability
projector. The ordinary cutoff is \(b\); the upper-root character
selects its generic line and normalizes the value at the identity to one.

Suppose the leading residue has degree two. Successive cancellation of
the \(k_2\)-valued graded characters gives
\(\Gamma=\lambda_*(\xi_*\circ N_{L/K})\), with
\(\Sw(\xi_*)=m\) and
\(h_0=\Sw(\lambda_*)<m\). At positive \(h_0\) the
leading residue of \(\lambda_*\) lies outside \(k_2\); at \(h_0=0\)
it is regular tame over \(K\), since \(\Gamma\) is regular.
Choose ordinary coefficients \(T^{-m}t_*\) for \(\xi_*\) and
\(u_*=T^{-h_0}c_*\) for \(\lambda_*\). For \(h_0>0\), put
\(D=m-h_0\), \(a=t_*+T^Dc_*\), \(X=t_*\),
\(p_*=t_*+t_*^\sigma\), and
\(e_*=c_*(p_*+T^Dc_*)\). The bases
\((1,a,e_*,ae_*)\) and \((1,X,e_*,Xe_*)\) differ at depth \(D\),
and the cyclic basis \((1,a,T^De_*,aT^De_*)\) stretches the second
block by \(T^D\). Write
\(A_i=1+T^i\End_{\OO_F}(\OO_L)\) and
\(B_i=1+T^i\End_{\OO_K}(\OO_L)\).
Put \(m=2\ell-1+\kappa\), \(\kappa\in\{0,1\}\), and \(b=\ell+\kappa\). For \(h_0=2e-1\) the centralizer type has cutoff \(e\); for \(h_0=2e\) its representation cutoff is \(e\) and its character cutoff is \(e+1\). At odd top its full inducing subgroup is
\[
J_4=L^\times B_eA_\ell,
 \qquad \Lambda_\Gamma|_{L^\times B_e}
       =(\xi_*\circ\det_K)\Lambda_{\lambda_*}.
\]
At even top there is additionally the upper representation of Lemma~\ref{lem:upper-gl2-action}. On its normalized semilinear generators it commutes with the lower type; field residue units act by \(\Omega\), while the lower factor retains its \(\Lambda_{\lambda_*}\)-action. This is the tensor product defining the canonical type. A semilinear endomorphism, even after left multiplication by a \(K\)-linear endomorphism, has zero \(F\)-trace; this proves the mixed central character assertion. Determinant-one extensions on odd residue tori fix the remaining scalar.

At \(m=2\ell\), write
\(\beta=T^{-m}M_{t_*}+M_{u_*}\) in the split \(K\)-basis, and for a semilinear residue matrix \(Y\sigma\) define the normalized operator
\[
 \mathsf D_{\mathrm{up}}(Y)
 =\psi_F\!\left(-\tr_F
            (\beta T^\ell\widetilde Y\sigma)\right)
       \Lambda_\Gamma(1+T^\ell\widetilde Y\sigma).
\]
The ordinary character on \(A_{\ell+1}\) makes this independent of the lift. Multiplication of the two matrices adds the \(K\)-linear term \(T^{2\ell}YZ^\sigma\). Its lower coefficient has remaining depth \(2\ell-h_0>0\); its upper coefficient gives exactly
\(\Psi_K(\bar t_*\tr(YZ^\sigma))\), proving \eqref{eq:absorbed-12} for these operators. On a \(K\)-linear middle matrix \(X\), the entire lower ordinary contribution cancels from the normalization. The remaining radical action is
\[
 R_{\xi_*}(\tr X)\,
          \Psi_K(\bar t_*\det X),\qquad
 R_{\xi_*}(x)=\xi_*(1+T^\ell\widetilde x)
                  \psi_K(-T^{-\ell}t_*\widetilde x).
\]

On the two diagonal blocks this is
\(R_{\xi_*}(x_1)R_{\xi_*}(x_2)\), by the refinement relation. In particular the upper-left diagonal refinement is \(R_{\xi_*}\), and the quadratic test has exactly its inverse, since \(\eta=\xi_*^{-1}\). This identifies the action on the entire radical. For a field unit \(g\), conjugation commutes with the coefficient \(\beta\) and sends \(Y\) to \(gY(g^\sigma)^{-1}\); hence its normalized action satisfies \eqref{eq:absorbed-13} with no affine character. Its restriction to the odd residue torus is the determinant-one implementation constructed in Lemma~\ref{lem:upper-gl2-action}. Changing a middle lift from the split to the integral basis costs \(\ell+D\ge\ell+1\); the ordinary trace is subtracted exactly, and its product with a middle increment has depth \(2\ell+D>m\). Thus this identification also has no extra scalar in the companion calculation.

The generic line and the change of basis. For a \(K\)-linear increment of depth \(e\), the difference between its integral-basis and split lifts has depth \(e+D\ge b\). For odd \(h_0\), the additional mixed term starts after \(m\), since \(2e+D=m+1\). For even \(h_0\), its only potentially visible degree is \(2e+D=m\). If \(P\) is the leading change-of-basis matrix and \(\widehat Z\) the \(K\)-linear increment, that trace is
\[
\tr_F\bigl(M_{t_*}[P,\widehat Z]\widehat Z\bigr)=0.
\]
Indeed \(M_{t_*}\) commutes with \(\widehat Z\), so cyclicity cancels the two terms. Higher terms have larger depth. Thus the change of lift is accounted for by its linear ordinary trace. Evaluating an upper-unipotent element of the type at the first basis vector removes its field component to depth \(e\). Its two diagonal blocks, which are both field multipliers and upper unipotent, are the identity to the required precision.

At even lower Swan \(h_0=2e\), the normalized lower operators are
\begin{equation}
\mathsf D_\lambda(Z)
 =\psi_K\bigl(-\tr_K(u_*T^e\widetilde Z)\bigr)
       \Pi(1+T^e\widetilde Z),\qquad Z\in M_2(k_2),
\label{eq:absorbed-18}
\end{equation}

The remaining upper \(K\)-root gives the lower generic line; the upper semilinear and diagonal classes give the upper generic line at even top. These statements prove the generic character, including \eqref{eq:absorbed-18} at the lower middle depth. They also give, on the upper-left diagonal field increment,
\begin{equation}
\Lambda_\Gamma(\diag(M_{1+T^ey},I))
   =\xi_*(1+T^ey)\,\mathsf D_\lambda(\bar yE_{11})
\label{eq:absorbed-26}
\end{equation}
at even lower Swan. At depth \(e+1\) the second factor is one. At odd lower Swan it is already one at depth \(e\). The reason no omitted linear factor remains in \eqref{eq:absorbed-26} is that the upper-left block of multiplication by \(a\) is exactly \(M_X\).

The probability projection. At odd top, average over the cyclic upper shears of depth \(b\), with upper parameter modulo \(T^D\); at even top use depth \(\ell\). In either case this is a probability average with individual weight \(q^{-4D}\). In the integral basis its upper parameters have depth \(\ell-D\). Repetitions on the subgroup already acting generically on the initial type vector leave the probability average unchanged. Indeed in cyclic coordinates the group
\((N_4\cap\mathsf K_\ell^{(4)})\mathsf K_b^{(4)}\)
has the character given by the linear trace against \(T^{-m}A\), where \(A\) is multiplication by \(a\).
Mixed products have depth \(\ell+b>m\), and products of two strictly upper increments have zero pairing with \(A\).
Factor each element as an upper block shear times a block lower triangular matrix.
The diagonal blocks of the latter are upper unipotent modulo \(T^b\), and its lower block gains \(D\) in the integral basis.
It therefore acts on the initial generic vector by the indicated character, by the block laws above.
The shear parameter runs uniformly over \(T^\ell M_2(\OO_F)\), with \(T^{\ell+D}M_2(\OO_F)\) already acting generically.
This gives the asserted probability average, with Whittaker value one by left equivariance. This verifies the ordinary and right-generic laws used by the Rankin--Selberg integral even when \(\ell-D<0\).

For \(h_0=0\), the lower compact type is the Green cuspidal representation
of \(\GL_2(k_2)\) attached to \(\lambda_*\), with its normalized
finite Whittaker line. Choose \(w\in k_4\setminus k_2\) and use
\(a=t_*+T^m w\), so \(D=m\) and
\(e_*=w(p_*+T^m w)\) has regular residue. Its split generic character
is \(z\mapsto\Psi_K(z/\bar p_*)\).
The same upper-root probability average applies to this compact vector.
Its lower ordinary group acts trivially, and the upper Heisenberg
operators at even top are those already constructed. The preceding
block estimates therefore give both right laws and value one also here.

Finally a unit in \(1+T\OO_F[a]\) belongs to the principal field
subgroup of the simple character and acts on the compact vector by
\(\Gamma\). It centralizes \(a\) and preserves the ordinary group.
On normalized middle operators its conjugation changes only the
ordinary trace that was subtracted in their definition; the remaining
lower product errors at even lower conductor \(2e\) have depth at
least \(2e+1\). Thus it commutes with the ordinary and generic
projectors, and its field value survives. Lemma~\ref{lem:companion-vector-independence}
permits every monic quadratic polynomial in the companion basis.

To pass from the adapted generator \(a\) just used to an arbitrary
regular ordinary choice \(a'=a+\Delta a\), note that
\(v_L(\Delta a)\ge m+1-b=\ell\). Identify the two power bases
by their indices. Their companion matrices \(A,A'\) coincide
modulo \(T^\ell\) by the characteristic polynomial. Hence the
ordinary character on \(\mathsf K_b\) and the generic character on
the upper roots are unchanged. We check the field value separately,
since the two power orders need not be equal. For
\(p\in1+T\OO_F[Z]\) the matrix \(p(A')p(A)^{-1}\) belongs to
\(\mathsf K_{\ell+1}\), and
\[
 \tr\bigl(A(p(A')p(A)^{-1}-I)\bigr)
 \equiv \Tr_{L/F}\bigl(a(p(a')/p(a)-1)\bigr)
                      \pmod {T^{2\ell+1}}.
\]
Indeed let \(A(s)\) be the companion of the characteristic
polynomial of \(a+s\Delta a\). Its coefficient of \(s^i\), for
\(i\ge1\), has depth at least \(i\ell\) by multilinearity of
the determinant. Thus in the display only the linear terms in
\(s\) matter, because \(p-1\) is divisible by \(T\).
Over \(F[[s]]\) the moving power basis is invertible at zero.
Differentiating the similarity with multiplication by
\(a+s\Delta a\) gives \(A'(0)=M_{\Delta a}+[A,D']\) for some
matrix \(D'\), in the power basis of \(a\). Cyclicity kills
the commutator against \(Ap'(A)p(A)^{-1}\), giving the asserted
linear identity. Since \(2\ell+1>m\), the two ordinary laws now
give the same multiplier for the change from \(p(a)\) to \(p(a')\).
This proves the assertion for every regular choice.
\end{proof}

\begin{lemma}[Companion vectors for integral period-two types]
\label{lem:integral-period-two-companion-vector}
Let \(\pi\) be the second family of
Definition~\ref{def:integral-quartic-pairs}. Let \(E/K\), \(\beta_0\)
and \(\lambda_0\) be the type field, minimal coefficient and field
character of \(\Pi_0\). Choose an ordinary coefficient \(C\) of
\(\xi\), and put \(A=T^m(C+\beta_0)\),
\(\xi_E=\lambda_0(\xi\circ N_{E/K})\), and
\(\ell=\lceil m/2\rceil\), \(b=\lfloor m/2\rfloor+1\).
In a companion basis for its integral coefficient \(A\), there is a
Whittaker vector \(W_4\), of value one at the identity, with ordinary
right character \(\psi_m(\tr(M_A(h-I)))\) on
\(\mathsf K_b^{(4)}\) and the generic right character on
\(N_4\cap\mathsf K_\ell^{(4)}\).
It retains the right field character \(\xi_E\) on
\(1+T\OO_F[A]\).
\end{lemma}
\begin{proof}
Let \(\beta_0\in E\) be the minimal coefficient of the interior type,
with \(v_E(\beta_0)=-r_0\), and let \(C\) be an ordinary coefficient
of \(\xi\). Write \(q=|k|\), \(Q=q^2\), and set
\[
 \begin{gathered}
 j=(r_0+1)/2,\quad D=m-j,\quad s_0=2D+1,\quad
 m=2\ell-1+\kappa,\quad \kappa\in\{0,1\},\\
 a=\ell-D,\quad b=\ell+\kappa,\quad
 A=T^m(C+\beta_0),\quad X=T^mC,\quad p_X=X+X^\sigma,\\
 \rho=(A-X)(A-X^\sigma),\qquad \varpi_E=T^{-D}\rho.
 \end{gathered}
\]
Here \(1\le j\le m\), \(D\ge0\), \(p_X\in\OO_F^\times\),
and \(v_E(\varpi_E)=1\). No sign condition on \(a\) is needed.
Write \(N_\varpi=N_{E/K}(\varpi_E)\),
\(P_\varpi=\Tr_{E/K}(\varpi_E)\), and
\(\Psi_K=\Psi\circ\Tr_{k_2/k}\).
The integral basis $(1,A,\varpi_E,A\varpi_E)$ differs from
the split basis $(1,X,\varpi_E,X\varpi_E)$ by
$1+\frP^{s_0}$, where $\frP$ is the radical of
\[
 \mathfrak A^-=
 \begin{pmatrix}
 M_2(\OO_F)&T M_2(\OO_F)\\
 M_2(\OO_F)&M_2(\OO_F)
 \end{pmatrix}.
\]
The original cyclic basis $(1,A,\rho,A\rho)$ stretches the second
block by $T^D$.  Let $\mathfrak B$ be the $K$-centralizer order.
The local type recursion gives
\[
 J^1=U_E^1U_{\mathfrak B}^{j}U_{\mathfrak A^-}^{m},
 \qquad
 H^1=U_E^1U_{\mathfrak B}^{j}U_{\mathfrak A^-}^{m+1},
 \qquad J=E^\times J^1.
\]
On $U_{\mathfrak B}^{j}$ its scalar is
\[
 \xi(\det_K {\varkappa})\,
       \psi_F\bigl(\tr_F(\beta_0({\varkappa}-I))\bigr),
\]
and on $U_{\mathfrak A^-}^{m+1}$ it is ordinary for $C+\beta_0$.

For $n\in N\cap J$, evaluation at the first basis vector puts its
field component in $U_E^j$, and hence $n\in U_{\mathfrak A^-}^j$.
Below grade $m$, the remaining increments are $K$-linear.
A diagonal block that is both a field multiplier and strictly
upper triangular is zero.  Lift the remaining upper-right
$K$-linear part by an upper unipotent in the original flag.
Its split lift is square-zero, has determinant one, and has trace
zero against $C$.  The basis discrepancy starts at grade
$j+s_0$, and the mixed terms are invisible because
\begin{equation}
                         2j+s_0=2m+1.
 \label{eq:period-two-low-mixed-bound}
\end{equation}
Its simple character is therefore the original generic character.
The remaining element of $N\cap H^1$ is ordinary.
At grade $m$, $N\cap J$ gives the full upper Lagrangian for odd
$m$, or one isotropic line in each diagonal plane for even $m$.
This determines the unique generic line, including its linear
character.  Let $W_0$ be its compact Whittaker function, supported
on $NJ$, with $W_0(1)=1$.

In original coordinates put $U_Y=n_+(T^\ell Y)$ and form
\begin{equation}
 W_4(g)=q^{-4(D+\kappa)}
 \sum_{Y\in M_2(\OO_F/T^{D+\kappa})}
           \psi_N(U_Y)^{-1}W_0(gU_Y).
 \label{eq:period-two-low-projection}
\end{equation}
In the integral basis its upper parameter is $T^aY$.
The first omitted digit has grade $m+\kappa$ and already acts by
the generic character.  Thus $W_4(1)=1$.
We verify that this average is the ordinary probability projection
followed by the upper generic projection. Work first in the cyclic
basis. Put \(P^-\) for the lower block parabolic. On
\(P^-\cap\mathsf K_b^{(4)}\) the vector \(W_0\) already has the
required ordinary character. Indeed, after the stretch the two
diagonal increments have grade at least \(m+1+\kappa\), and
the lower-left increment has grade at least \(m+s_0+1+\kappa\).
Trace is invariant under the change of basis.

Write an element of \(\mathsf K_b^{(4)}\) in two-by-two blocks.
The factorization
\[
 \begin{pmatrix}D_1&R\\L&D_2\end{pmatrix}
   =n_+(S)\begin{pmatrix}D_1-SL&0\\L&D_2\end{pmatrix},
 \qquad S=RD_2^{-1},
\]
has \(S\in T^b M_2(\OO_F)\) with uniform measure, since \(D_2\)
is an integral unit and the other change is a translation.
The ordinary projector on \(W_0\) is therefore the normalized
upper-block average at depth \(b\) with inverse generic weight.
The ordinary weight here is a character since \(2b>m\).
The upper generic projection at depth \(\ell\) extends this average
to \(T^\ell M_2(\OO_F)\). Indeed the two diagonal upper unipotents
of depth \(\ell\) are in \(N\cap J\) in the original flag, by
\(2\ell\ge m\). Their left and right multiplications on the upper
block preserve its \(21\)-entry and its lattice. Thus they supply
their generic values throughout this average.

In the integral basis this gives exactly the domain
\(T^aM_2(\OO_F)/T^bM_2(\OO_F)\) and mass
\(q^{-4(D+\kappa)}\) per class. In particular, for odd \(m\)
the projection assigns mass \(q^{-4D}\) to each class
\begin{equation}
 Z\in T^aM_2(\OO_F)/T^\ell M_2(\OO_F).
 \label{eq:adjacent-odd-projection}
\end{equation}
All elimination took place before the stretch, so \(a\le0\)
presents no exception. Equivalently the relevant type groups are
\(J_K=E^\times(1+\frP_K^j)\) and \(J_4=J_K(1+\frP^m)\),
with \(U_E^1(1+\frP_K^j)\subset H_4^1\) acting by the interior
type.

For a unit \(u\in1+T\OO_F[A]\), the inclusion \(U_E^1\subset H^1\)
gives the compact-vector value \(\xi_E(u)\). The unit commutes with
\(A\), preserves the companion lattice and its ordinary projector,
and commutes with the normalized middle operators by cancellation
of the ordinary trace. Its character therefore survives the generic
projection as well.

Write \(\mathsf W_E\) for the action on the upper finite quotient
after division by the interior field character. For the following
Fourier formula assume \(m\) odd. On its semilinear quotient write
\(t=T^mC\), \(p_t=t+t^\sigma\), and
\(n_0=\overline{N_\varpi/T}\).
Its complete normalized cocycle is
\[
 c_\xi((x,z),(x',z'))=
 \Psi_K\!\left(\bar t(xz'^\sigma+zx'^\sigma)\right).
\]
In the Schr\"odinger model on functions on \(k_2\), let
\[
 (\mathcal F_{\bar p_t} f)(v)=q^{-1}\sum_{w\in k_2}
       \Psi_K(\bar p_tvw^\sigma)f(w),\qquad
 (S_{n_0}f)(v)=f(n_0^{-1}v).
\]
The trace calculation in Proposition~\ref{prop:rev-found-normalizer-sign} for the period-two type
is the normalizer formula
\begin{equation}
 \mathsf W_E(\varpi_E)=-S_{n_0}\mathcal F_{\bar p_t}.
 \label{eq:adjacent-odd-normalizer}
\end{equation}
The negative sign is part of that canonical extension, not a
consequence of determinant-one uniqueness on the odd residue torus.
The normalized generic vector is the constant function \(q^{-1}\);
hence its coefficient at \(\mathsf W_E(\varpi_E^{-1})\) is \(-q^{-1}\).

For odd \(m\) this is the same pointed normalizer formula
for every odd minimal Swan conductor \(r_0<2m\).  Indeed, \(\beta_0YY'\) has positive trace valuation on the
middle quotient, its radical values are unchanged after the
ordinary subtraction, and \(\varpi_E\) commutes with \(C+\beta_0\).
Thus there is no affine shift in its action.
The generic upper Lagrangian and its value-one dual pair are the same.
This identifies the complete quotient and the prescribed normalizer lift.
For even \(m\) the middle classes instead lie in the two diagonal
blocks. Multiplication by \(\varpi_E\) interchanges them, with
conjugation by \(n_0\) on the block moved to the first position.
The even case of Proposition~\ref{prop:rev-found-normalizer-sign}
then gives the negative interchange in its normalized coordinates.

The preceding grade bounds use only \(r_0<2m\), so the construction
covers both \(r_0<m\) and \(m\le r_0<2m\), including \(D=0\).
Lemma~\ref{lem:companion-vector-independence} transports the vector
to every monic quadratic companion polynomial.
\end{proof}

\subsection{Rank-two integral formulas}

For a common inducing field the equal-rank integral reduces to two Tate factors. For two minimal ramified types of unequal Swan conductor or distinct leading norm residues, the row integral evaluates each characteristic polynomial at the other ordinary coefficient.

\subsubsection{A common quadratic inducing field}

\begin{lemma}[The pair with a common ordinary coefficient]
\label{lem:native-quadratic-common-tate}
In the minimal ramified presentation let two quadratic types over
\(K\) of Swan \(2a-1\) have the same ordinary coefficient
\(\beta=T^{-a}X\) and type field \(D=K[X]\), with \(X\) a
uniformizer. Let \(\varphi\) be the product of their field labels.
Their equal-rank functional equation for \(\psi_K(T^{-a}\,\cdot)\)
is Tate's functional equation for \(\varphi\) and
\(d\mapsto\psi_K(T^{-a}[X]d)\), where \([X](u+vX)=v\).
\end{lemma}
\begin{proof}
Write \(X^2+pX+n=0\), and let \(H=1+\frP^a\) for the period-two
order. Choose opposite Whittaker seeds on \(N_2D^\times H\).
Their product at the matrix of multiplication by \(b\) times an element
of \(H\) equals \(\varphi(b)\) by the ordinary character law.
For \(b=b_0+b_1X\) the bottom row is
\(l(b)=(b_1,b_0+pb_1)\). Its \(H\)-orbit is \(l(bU_D^a)\):
at \(1\) the row increment is
\((T^{\lfloor a/2\rfloor},T^{\lceil a/2\rceil})\OO_K\),
and multiplication by \(b\) normalizes \(H\). Haar measure pushes
forward to uniform measure on each such orbit. The original integral
is therefore the Tate integral up to its common quotient-measure factor.
In the dual integral write \(gw_2=M_b {\varkappa}\) with \({\varkappa}\in H\), using
\(w_2{}^tg^{-1}=(\det g)^{-1}gw_2\). The determinant character changes
the product to \(\varphi(b^\sigma)^{-1}\), since
\(\det H\subset U_K^{\lceil a/2\rceil}\subset U_D^a\), where
\(X^\sigma=X+p\). The row map has absolute determinant one and
\(l(b)w_2\cdot l(d)=[X](b^\sigma d)\), also for \(p=0\).
With the indicated self-dual measures this is precisely Tate's
transform, with the identical quotient-measure factor.
\end{proof}

\begin{proposition}[Pairs induced from a common quadratic field]
\label{prop:common-quadratic-pair}
Let $E/F$ be a separable quadratic extension of local fields of characteristic two, with involution $\sigma$.
For regular characters $\alpha,\eta$ of $E^\times$, let $\pi_\alpha,\pi_\eta$ be the supercuspidals attached to the induced Weil parameters. The quadratic Weil model realizes each of these representations by its character-twist functional equations \cite[Chapter~I, Theorems~4.6 and~4.7]{JacquetLanglands70}.
For $\psi_E=\psi\circ\Tr_{E/F}$,
\[
 \gamma_F(s,\pi_\alpha\times\pi_\eta,\psi)
 =\gamma_E(s,\alpha\eta,\psi_E)\,
  \gamma_E(s,\alpha\eta^\sigma,\psi_E).
\]
Consequently the automorphic factors equal the factors of the tensor product of the two induced Weil parameters.
\end{proposition}
\begin{proof}
Take the characters unitary, absorbing their real powers of the norm into $s$. Write $E^1=\ker N_{E/F}$, $\bar x=x^\sigma$, $B=\alpha\eta$, $B'=\alpha\eta^\sigma$ and $M=B|_{F^\times}=B'|_{F^\times}$.
We use self-dual additive measures throughout. For a field $K$ with additive character $\psi_K$ put
\[
 A_K(\lambda,s)=\int_K\lambda(x)|x|_K^{s-1}\psi_K(x)\,dx .
\]
Here and below the Fourier transform of a homogeneous distribution is interpreted by Tate's local functional equation. Thus
$A_K(\lambda^{-1},1-s)=\gamma_K(s,\lambda,\psi_K)$ and
$A_K(\lambda,s)A_K(\lambda^{-1},1-s)=1$ in characteristic two.

We use the local quadratic model of Jacquet--Langlands \cite[Chapter~I, \S\S1,4]{JacquetLanglands70}. Write $a(y)=\diag(y,1)$ and let $R$ be the Weil representation of the norm form on $E$.
Choose $f_1,f_2\in\mathcal S(E)$ of ${E^1}$-weights $\alpha^{-1},\eta^{-1}$ respectively. For the first Whittaker function take
\[
 W_1(a(Nt)g_0)=|Nt|^{1/2}\alpha(t)(R(g_0)f_1)(t),
 \qquad g_0\in\SL_2(F),
\]
extended by zero on the other determinant coset. Define $W_2$ with $\eta,f_2$. The two Whittaker characters coincide since $\psi=\psi^{-1}$.
The formulas for $R(n(u)),R(\diag(v,v^{-1})),R(w)$ are respectively multiplication by $\psi(uNx)$, the operator $\omega_{E/F}(v)|v|f(vx)$, and a scalar times Fourier transformation for $(x,y)\mapsto\psi_E(x\bar y)$.

We verify the model on this determinant coset directly from
the rank-two standard comparison. For \(f=f_1\), regularity
makes the weight on \(E^1\) nontrivial, so \(f\) vanishes
near zero. The prescription at \(g_0=1\) gives a smooth
compactly supported function on \(F^\times\). It occurs as
\(W(a(y))\) in \(\pi_\alpha\). Indeed translate a nonzero
Whittaker function to be nonzero at one and project by upper
unipotents onto arbitrarily small additive balls about one.
Diagonal translations and linear combinations give all such
functions. The two upper triangular laws follow by translation,
using \(\omega_{\pi_\alpha}=\omega_{E/F}\alpha|_{F^\times}\).

Write \(\widehat f\) for the transform with pairing
\(\psi_E(xy)\). The candidate for \(W(a(Nt)w)\) is
\[
 \lambda_{E/F}(\psi)|Nt|^{1/2}\alpha(t)\widehat f(\bar t),
\]
again zero off the norm group. The transformed function
\(t\mapsto\widehat f(\bar t)\) has the original weight and
also vanishes near zero. For any ground character \(\mu\),
the Mellin integral of the initial function against
\(\mu(y)|y|^{s-1/2}\) is the Tate integral of \(f\) at
\(\alpha(\mu\circ N),s\), up to the fixed measure factor
for the norm. In the dual integral insert
\(\omega_{\pi_\alpha}(y)^{-1}W(a(y)w)\) against
\(\mu^{-1}(y)|y|^{1/2-s}\). Since
\(\alpha(t)/\omega_{\pi_\alpha}(Nt)=\alpha(\bar t)^{-1}\),
changing \(t\) to \(\bar t\) gives the dual Tate integral
with the same measure factor and the indicated induction
constant. Their functional equation is exactly the rank-two
one by induction of the twisted line. Mellin inversion for
all \(\mu\) proves the proposed Weyl action, including
vanishing on the other coset. The calculation applies again
after each generator since the weight is preserved. This proves
the formulas for every \(g_0\), and likewise for \(\eta\),
without any pair comparison.

Write $(c,d)$ for the bottom row of $g_0$. Up to a common constant, the quotient measure on $N\backslash\GL_2(F)$ is $|y|^{-1}d^\times y\,dc\,dd$, $y=\det g$. Indeed, in matrix coordinates with fixed $c\ne0$, the top row has coordinates $(x,(xd-y)/c)$, and the upper-unipotent action translates $x$ by $uc$. In the product $W_1W_2$ the factors $|y|^{1/2}$ cancel the factor $|y|^{-1}$. The two upper Bruhat phases cancel, and the torus multipliers $\omega_{E/F}(c)$ square to one. With $a,b$ the variables in $f_1,f_2$ respectively the remaining additive phase is
\[
 \psi\big(d(Na-Nb)/c\big)\,\psi_E((a-b)\bar t/c).
\]
The Bruhat integral also has the factor $|c|^{-2}$. The product of the two constant Weil indices is the same on both sides of the functional equation and cancels.

Put $D=Na-Nb$, $x=a-b$, and define the row transform
\[
 P_s(\Phi,D)=\int_{F^2}\Phi(c,d)M(c)|c|^{2s-2}\psi(dD/c)\,dc\,dd.
\]
Replace $y=Nt$ by $t\in E^\times$ using the probability measure of ${E^1}$. The determinant integration is the homogeneous Fourier transform
$A_E(B,s)B^{-\sigma}(x)|x|_E^{-s} M(c)|c|^{2s}$,
up to a positive measure constant common to both sides. Consequently the original equal-rank integral has kernel
\[
 A_E(B,s)B^{-\sigma}(a-b)|a-b|_E^{-s}P_s(\Phi,D)
\]
against $f_1(a)f_2(b)\,da\,db$ on the open set $D\ne0$.
To justify this kernel take the supports of the \(f_i\) above
disjoint compact open sets of nonzero norms. Work first with
\(0<\Re s<1/2\). The original integral and its dual converge
absolutely by compact support modulo the centre and the upper
unipotent group. On the centre the row test cuts off large
scalars and the powers at zero are \(2\Re s\) and \(2-2\Re s\).
Truncate \(y\) to a compact annulus and keep \(c\) away from zero
before expanding the two Bruhat integrals. Integrating in \(d\)
first kills all sufficiently small \(c\), uniformly in the
annulus, since \(D\) stays away from zero. The remaining
frequencies \(x/c\) lie in a compact subset of \(E^\times\).
On it the annular Tate transforms converge uniformly. Small
shells converge absolutely and all sufficiently large shells
vanish by translation inside the cosets of a fixed open unit
group on which the multiplicative character is trivial. Thus the
cutoffs may be removed after expansion, also for the dual kernel.

In characteristic two $w\,{}^tg^{-1}=(\det g)^{-1}gw$ for $w=\left(\begin{smallmatrix}0&1\\1&0\end{smallmatrix}\right)$. Thus the dual integral uses these same $f_i$, the exponent $1-s$, the extra determinant character $M^{-1}$, and $\Phi^\#(c,d)=\widehat\Phi(d,c)$. Since $B(t)M(Nt)^{-1}=B^{-\sigma}(t)$, the determinant transform now uses $B^{-\sigma}$. Integrating the Fourier transform in $d$ and substituting $C=D/c$ gives exactly
\[
 \int\Phi^\#(c,d)M(c)^{-1}|c|^{-2s}\psi(dD/c)\,dc\,dd
 = M(D)^{-1}|D|^{1-2s}P_s(\Phi,D).
\]
Right translation by $w$ has absolute determinant one. All Haar constants in the two kernels therefore agree.

Average $a,b$ on their norm shells. By the prescribed ${E^1}$-weights the orbit of the common multiplier cancels, leaving one copy of ${E^1}$. Set
\[
 U_s(a,b)=\int_{E^1}\eta(h)^{-1}B^{-\sigma}(a-bh)|a-bh|_E^{-s}\,dh,\quad
 V_s(a,b)=\int_{E^1}\eta(h)^{-1}B(a-bh)|a-bh|_E^{s-1}\,dh .
\]
Indeed both $B^{-\sigma}$ and $B$ restrict to $B$ on ${E^1}$.
The automorphic functional equation, tested on arbitrarily small norm shells about $Na,Nb$, gives for $D\ne0$
\[
 \gamma_F(s,\pi_\alpha\times\pi_\eta,\psi)A_E(B,s)U_s(a,b)
 =A_E(B^{-\sigma},1-s)M(D)^{-1}|D|^{1-2s}V_s(a,b).
\]
Here $P_s(\Phi,D)$ can be made nonzero by supporting $\Phi$ near $(1,0)$, where its phase and character are trivial. Local constancy on disjoint norm shells justifies evaluating the two kernels at the selected norms.

Choose $\vartheta\in E$ of trace one and put $J(\lambda,s)=\int_F\lambda(\vartheta+z)|\vartheta+z|_E^{s-1}dz$. Take $0<\Re s<1/2$. The chart
$h=(\vartheta+z)/(\bar\vartheta+z)$ omits only $h=1$ and has measure $C|\vartheta+z|_E^{-1}dz$: multiplication by an element of ${E^1}$ acts projectively on the lines $E^\times/F^\times$, which gives this invariant measure. At $(a,b)=(1,1)$, $1-h=1/(\bar\vartheta+z)$, and hence
\[
 U_s(1,1)=C J(B',s).
\]
Set $a=1+e\vartheta,b=1$ for $e\in F^\times$ tending to zero, so $D=e(1+eN\vartheta)$. Near $h=1$ use $r=1/z$, hence
$h=1+r/(1+\bar\vartheta r)$ and $dh=C|1+\bar\vartheta r|_E^{-1}dr$.
For small $e,r$ the identity
\[
 a-h=\frac{e\vartheta-r+erN\vartheta}{1+\bar\vartheta r}
\]
shows $|a-h|_E\asymp\max(|e|,|r|)^2$, since $1,\vartheta$ form an $F$-basis. Dominated convergence gives $U_s(a,1)\to C J(B',s)$.
For $V_s$ the region away from $h=1$ vanishes after multiplication by $|D|^{1-2s}$. In its complement substitute $r=ew$. After multiplication by $M(D)^{-1}|D|^{1-2s}$, the factors at $e$ cancel, and the integrand is bounded by a constant times $\max(1,|w|)^{2\Re s-2}$. Consequently
\[
 M(D)^{-1}|D|^{1-2s}V_s(a,1)\longrightarrow C J(B,s).
\]

Finally use $x=y(\vartheta+z)$, $y=\Tr(x)$, to disintegrate the rank-one Tate distribution on $E$. Its additive Jacobian is a fixed constant times $|y|$. The integral along the trace fiber converges absolutely in the chosen strip; testing the resulting pushforward distribution against $\psi(y)$ gives
\[
 A_E(\lambda,s)=C'J(\lambda,s)A_F(M,2s)
 \qquad (\lambda=B,B').
\]
For this last evaluation truncate to the lattice
\[
 L_{n,m}=\{x\in E:|\Tr x|\le q^n,\ |x|_E\le q^m\}.
\]
Multiplication by its indicator averages the Fourier transform
over \(1+L_{n,m}^{\perp}\) at frequency one, with total mass one
by self-duality. For \(n,m\) large this lies in a neighbourhood of
constancy, so the result is \(A_E(\lambda,s)\). For fixed large
\(n\) let \(m\) tend to infinity. Absolute integrability on this
trace strip follows from the product of the absolute integrals
defining \(J\) and the truncated ground integral
with density \(|y|^{2\Re s-1}\). The latter Fourier evaluation
with its character is already \(A_F(M,2s)\) for large \(n\)
by the same averaging. This proves the formula without a
restriction of distributions to the trace-zero line.
The constants \(C,C'\) cancel, and conjugation leaves
\(A_E(B^{-\sigma},1-s)=A_E(B^{-1},1-s)\). Substitution into the functional equation gives
$\gamma_F=A_E(B^{-1},1-s)/A_E(B',s)$, as asserted by Tate inversion. Meromorphic continuation removes the restriction on $s$ and any isolated zeros at which a division was used.
The tensor-product parameter is $\Ind_{E/F}B\oplus\Ind_{E/F}B'$. Its two induction constants have product $\lambda_{E/F}(\psi)^2=\omega_{E/F}(-1)=1$. Lemma~\ref{lem:equal-rank-cuspidal-euler} identifies the Euler factors and their duals, giving the epsilon comparison as well.
\end{proof}

\subsubsection{The row integral for two companion matrices}
\begin{lemma}\label{rev-unr-determinant}
Let \(h\ge1\). Suppose a quadratic Whittaker vector for \(\psi_h^{-1}\) has ordinary
right coefficient \(G\) on \(\mathsf K_b^{(2)}\), where
\(b=\lfloor h/2\rfloor+1\), and \(G\) is an integral companion
matrix in the basis \((1,Z)\). Put \(\ell=h+1-b\) and \(r=(0,1)\).
Let \(C\in\GL_2(\OO_F)\) commute with \(G\).
On the support of the vector the condition
\(g^{-1}e_1\equiv C e_1\bmod T^\ell\) implies
\(g C\in N_2 \mathsf K_\ell^{(2)}\).
The condition \(r g\equiv r\bmod T^b\) implies
\(g\in N_2\mathsf K_\ell^{(2)}\).
\end{lemma}

\begin{proof}
Write \(v=g^{-1}e_1\), \(d=\det g\), \(v^\perp=(-v_2,v_1)\), and
\(Q_G(v)=v^\perp Gv\). Then \(r g=d v^\perp\).
Compare left translation by \(1+tE_{12}\) with right translation by
\(1+td\,v v^\perp\). In the first assertion \(v\) is integral and
primitive, so we may take \(td\in T^b\OO_F\). Comparison of
the two characters gives \(d^{-1}\equiv Q_G(v)\bmod T^\ell\).
In particular \(d^{-1}\equiv Q_G(Ce_1)=\det C\bmod T^\ell\),
because \(Ge_1=e_2\) and \(CG=GC\). The determinant of \(gC\)
and its last row are congruent to \(1\) and \(r\) respectively.
An upper row operation first kills the upper-right entry, proving
the assertion. In the second case use \(v_0=dv\equiv e_1\bmod T^b\)
and \(t/d\in T^b\OO_F\). This gives
\(d\equiv Q_G(v_0)\equiv1\bmod T^\ell\); the same row operation
applies.
\end{proof}

\begin{lemma}[Projected quadratic vectors]
\label{lem:quadratic-companion-projector}
Realize a quadratic type in the power basis \((1,Z)\), where
\(Z=T^h\beta\) is integral, and put \(G=M_Z\),
\(\ell=\lceil h/2\rceil\), \(b=\lfloor h/2\rfloor+1\).
There is a Whittaker vector of value one at the identity with ordinary
right character \(\psi_h(\tr(G(t-I)))\) on
\(\mathsf K_b^{(2)}\) and the generic right character on
\(N_2\cap\mathsf K_\ell^{(2)}\). It retains its type character
on \(1+T\OO_F[Z]\).
\end{lemma}
\begin{proof}
Start with the inducing type's generic coefficient, normalized to
value one. At tame level use the finite Whittaker vector, so the upper
law for \(h=0\) is on \(N_2(\OO_F)\). At a
positive even unramified minimal level choose its generic weight in
the finite Heisenberg representation. The upper unipotent line is isotropic and meets
the commutator radical trivially, since the companion subdiagonal
is one. Its image is therefore Lagrangian, and the required
generic weight occurs.
For a minimal ramified seed of Swan \(2h_0-1\), use the character
type on \(E^\times(1+\frP^{h_0})\) in the uniformizer basis.
Here \(\mathsf K_{\lfloor h_0/2\rfloor+1}^{(2)}
\subset 1+\frP^{h_0}\), and the ordinary trace on the upper
intersection is the required generic character. An even \(h_0\)
in this case does not require an upper weight on the seed.
The ordinary subgroup and the principal units of the type field
already act by their specified characters.

In a minimal type basis, let the integral generator be \(Z_0\) and
its depth exponent be \(h_0\). For a scalar translation or a higher
choice of exponent, put \(d=h-h_0\), \(c=T^hC\), and
\(Z=c+T^dZ_0\), with \(c=0\) when there is no translation.
The change to \((1,Z)\) is
\(B=\left(\begin{smallmatrix}1&c\\0&T^d\end{smallmatrix}\right)\).
Write \(n(x)=I+xE_{12}\) and \(l(x)=I+xE_{21}\).
For \(s\in T^b\OO_F\), the exact factorization is
\[
 B l(s)B^{-1}
 =n\!\left(\frac{c^2sT^{-d}}{1+cs}\right)
  \diag((1+cs)^{-1},1+cs)
  l\!\left(\frac{T^ds}{1+cs}\right).
\]
Remove the first factor by left Whittaker equivariance. The remaining
diagonal factor has level at least \(b\), and the lower entry gains
\(d\); these bounds put it in the original ordinary subgroup,
or in \(\mathsf K_1^{(2)}\) at tame level. Replacing the upper
phase denominator by one has depth at least \(2b-h>0\) in
its additive pairing. The scalar determinant's quadratic term also
has depth \(2b>h\). Upper/lower factorization now gives the raw
ordinary value \(\psi_h(\tr(G(t-I)))\) on
\(\mathsf K_b^{(2)}\).

Set \(H'=(N_2\cap\mathsf K_\ell^{(2)})\mathsf K_b^{(2)}\).
The two indicated characters agree on the intersection and define a
character \(\alpha_G\) of \(H'\); every mixed product error has
depth \(b+\ell>h\). With probability Haar measure, put
\begin{equation}\label{eq:quadratic-companion-projector}
 W_G(g)=\int_{H'}\alpha_G(t)^{-1}W_G^0(gt)\,dt.
\end{equation}
Left generic equivariance and the ordinary value just proved show
that the integral at the identity is one.

A unit in \(1+T\OO_F[Z]\) centralizes \(G\), preserves the
companion lattice, and already has its type value on the seed.
Conjugation preserves the ordinary projector. On the possible middle
quotient it is the identity modulo \(T\); after cancellation of the
ordinary trace its lift errors have depth at least \(2\ell+1>h\).
It thus commutes with the normalized upper-middle operators and
their generic projector, preserving its complete principal-unit
character on \(W_G\).
\end{proof}

\begin{lemma}\label{lem:native-quadratic-resultant}
Let \(K\) be a Laurent-series field of characteristic two. Consider
two scalar-minimal ramified quadratic supercuspidals of odd Swans
\(r=2a-1\) and \(r_\tau=2t-1\), with ordinary coefficients
\(\beta,\beta_\tau\) and field characters \(\zeta,\lambda\).
Suppose their Swans differ or their leading norm residues differ.
With \(Q\) the residue cardinality and \(f_b(Y)=N_{K[b]/K}(Y+b)\),
their automorphic epsilon factor for the logarithmic character is
\[
 Q^{2\max(r,r_\tau)(1/2-s)}
 \zeta(f_{\beta_\tau}(\beta))^{-1}\lambda(f_\beta(\beta_\tau))^{-1}.
\]
\end{lemma}
\begin{proof}
Write \(P=K[\beta]\), \(X=T^a\beta\), and let \(\frP_K\) denote
the radical of the period-two order of the first type. First assume \(t\le a\). Put \(A=T^a\beta_\tau\), and write \(p_D,n_D\) and
\(p_A,n_A\) for the linear and constant coefficients of the respective
quadratic polynomials of \(X\) and \(A\) over \(K\). Put
\(L=p_D+p_A,\ M=n_D+n_A\).
Then \(v_K(L)\ge1\) and \(v_K(M)=1\): at equal break the two leading
norm residues are distinct, and below that break \(n_A\) has greater
valuation. Let \(D_e,E_{e'}\) be the multiplication matrices of
\(e=M+LX,\ e'=M+LA\) in the power bases. With
\(n(h)=1+hE_{12}\), direct multiplication gives
\begin{equation}\label{rev-period-companion-shear}
 D_e\,n(L)=E_{e'} .
\end{equation}
In particular \(v_P(e)=v_{K[A]}(e')=2\).

We use \(\psi_a(b)=\psi_K(T^{-a}b)\) and ordinary Whittaker
vectors of opposite characters with coefficients \(X,A\); for \(t<a\)
scale the second basis vector in the test by \(T^{a-t}\).
Write \(\mathcal H=1+\frP_K^a,\ j=\lfloor a/2\rfloor,\
l=\lceil a/2\rceil\). Take a Schwartz function on rows by
\[
 \Phi((0,1)+v)=
 {\bf1}_{T^j\OO_K\oplus T^l\OO_K}(v)
             \psi_a(Mv_1+Lv_2).
\]
With \(Q\) the residue cardinality of \(K\), its transform has value \(Q\psi_a(w_2)\) on
\((M,L)+(T^{l+1}\OO_K,T^{j+1}\OO_K)\) and vanishes
elsewhere. Indeed the volume of the original row lattice for the
self-dual measure is \(Q^{a+1-j-l}=Q\).

The last row of the multiplication matrix of \(b_0+b_1X\) is
\((b_1,b_0+p_Db_1)\). The original row condition on the support
\(N_2 P^\times\mathcal H\) thus cuts out \(N_2\mathcal H\). For the stretched test we only need its values on \(\mathcal H\) and
its right field action. Factor \({\varkappa}'=1+Z\) there as
\(n(x)L_0\) with \(L_0\) lower triangular. Here \(x\) has depth
at least \(j+1\), the diagonal increments have depth at least \(l\),
and the lower entry has depth at least \(j\). In the original test
basis the lower entry gains \(a-t\), so \(L_0\) is ordinary there.
Evaluate \(n(x)\) on the left. Since \(j+1+l=a+1\), the cross term
\(x((L_0)_{22}-1)\) is invisible. This gives the trace against the
companion of \(A\) throughout \(\mathcal H\), also after conjugation
by \(n(L)\), which normalizes \(\mathcal H\).
On \({\varkappa}'\) the ordinary exponents sum to
\(MZ_{21}+LZ_{22}\), which the row character cancels.
The original integral is the positive volume
\(\vol((N_2\cap\mathcal H)\backslash\mathcal H)\).
In the dual integral change variables to \(h=w_2g^{-t}\).
The row of the Fourier transform is \((h^{-1}e_1)^t\).
Its support viewed as field elements is
\(e+\pp_P^{a+2}=e(1+\pp_P^a)\),
so the dual quotient domain is the translate \(\mathcal H D_e^{-1}\).
Equation~\eqref{rev-period-companion-shear} extracts the two field characters at \(e^{-1},(e')^{-1}\), with a shear phase
\(\psi_a(-L)\). After multiplying the ordinary phases and the
Fourier phase, the constant cancels that shear. The varying exponent
is \((L,M+Lp_D)({\varkappa}'+({\varkappa}')^{-1}-2I)e_1\), which is killed by \(\psi_a\)
since the matrix increment has degree at least \(2a\) and
\(L,M\in T\OO_K\). Right translation leaves the quotient
volume unchanged. The determinant of \(D_e^{-1}\) has absolute value
\(Q^2\), so the Fourier volume and spectral weight give
\(Q^{2s-1}\). Returning to \(\psi_K\) removes the central powers
\(T^{2a}\) in the two field arguments and yields
\(Q^{2r(1/2-s)}\). Interchanging the two factors treats \(t>a\);
their leading norm residues still differ at equality.
\end{proof}

\begin{lemma}[The automorphic factor for a dominant scalar twist]
\label{lem:native-quadratic-high-scalar}
Over any Laurent-series field \(K\) of characteristic two, let the two
minimal ramified quadratic types have Swans \(2a-1,2t-1\), ordinary
coefficients \(\beta,\beta_0\), and field labels \(\lambda_0,\lambda\).
Twist the second type by a scalar \(\chi\) of Swan \(h\ge\max(a,t)\),
write \(C=\beta_0+C_\chi\), \(Z=T^h C\) and
\(\lambda_c=\lambda(\chi\circ N)\). If \(\tau\) is the twisted
test and \(f_b(Y)=N_{K[b]/K}(Y+b)\), then for the logarithmic character
the automorphic factor divided by \(\eps_K(s,\tau)^2\) is
\[
 \lambda_0(f_C(\beta))^{-1}\lambda_c(f_\beta(C)/C^2)^{-1}.
\]
\end{lemma}
\begin{proof}
We use the ordinary character for \(\psi_h(x)=\psi_K(T^{-h}x)\).
Compare the first type to \(1\boxplus1\), keeping the second type fixed.
Write \(A=T^h\beta\). Use its companion and the nilpotent
companion \(A_*=E_{21}\) as the two matrices \(A_i\), with
polynomials \(f_i\) and trace and norm coefficients \(p_i,n_i\).
Write \(G=M_Z\) and \(g_Z(W)=W^2+pW+n\), and set
\[
 L_i=p_i+p,\quad M_i=n_i+n,\quad P_i=M_iI+L_i A_i,\qquad
 Q_i=M_iI+L_iG .
\]
Here \(M_i\) is a unit and \(L_i\in T\OO_K\), because the
ramified test has scalar leading residue in characteristic two.
Thus \(P_i,Q_i\) are invertible, scalar modulo \(T\), and
\(P_i^{-1}=n(L_i)Q_i^{-1}\), as in the proof of Lemma~\ref{lem:native-quadratic-resultant}.

Put \(b=\lfloor h/2\rfloor+1,\ l=\lceil h/2\rceil\),
and write \(n(x)=I+xE_{12}\).
We use the probability projector of
Lemma~\ref{lem:quadratic-companion-projector} on
\(H'=(N_2\cap\mathsf K_l)\mathsf K_b\).
For the source, transport its ordinary seed from \((1,X)\) by
\(\diag(1,T^{h-a})\). For the reference take the spherical Whittaker function of
\(1\boxplus1\) of value one at the identity for
\(\psi_K(T\,\cdot)\), of conductor ideal \(\OO_K\).
Transport by \(B_*=\diag(1,T^{h+1})\), evaluating at
\(B_*gB_*^{-1}\). The upper parameter \(x\) becomes
\(T^{-h-1}x\), giving precisely \(\psi_h(x)\).
An upper/lower factorization in \(\mathsf K_l\) evaluates the lower
source factor by its ordinary character: its diagonal level is at
least \(\lceil a/2\rceil\), and its lower entry gains \(h-a\).
The weighted lower reference factor fixes the spherical vector.
The upper factor contributes the generic character. Thus the projected
source values divided by their ordinary traces have the same middle
function for \(A_i\bmod T=E_{21}\). More explicitly, substitute
\(\varkappa t\) in \eqref{eq:quadratic-companion-projector}; its
linear \(t\)-term cancels the projector character, and its product
and upper/lower corrections depend only on \(A_i\bmod T\), since
their degree is \(2l\ge h\). They vanish for odd \(h\).
On \(\mathsf K_b\) both normalized values are one.

We use \(\Phi_i(e_2+v)=1_{T^b\OO_K^2}(v)
\psi_h(M_i v_1+L_i v_2)\). In the original integral the row is
\(e_2\bmod T^b\); Lemma~\ref{rev-unr-determinant} puts \(g\) in
\(N_2\mathsf K_l\). If \(h=2l\), the row cut first gives
\(g=\diag(1+T^l x,1)\) modulo
\(N_2\mathsf K_b\). Comparing the right generic action of
\(1+T^l yE_{12}\) with its left action gives
\(\Psi(xy)=1\) for every \(y\in k\), hence \(x=0\).
Thus the domain is \(N_2\mathsf K_b\) in both parities. This gives the same nonzero quotient volume
for both sources, by cancellation of the two ordinary traces with
\(\Phi_i\). In the dual variable of Lemma~\ref{lem:native-quadratic-resultant} the Fourier support is
\(h'^{-1}e_1\equiv (M_i,L_i)^t\bmod T^l\). Comparing the left test
upper character with the right \(\mathsf K_b\) character, by
Lemma~\ref{rev-unr-determinant}, gives \((\det h')^{-1}\equiv Q_G((M_i,L_i)^t)\bmod T^l\).
The value \(Q_G((M_i,L_i)^t)\) is \(\det Q_i=\det P_i\), since \((M_i,L_i)^t=Q_ie_1\).
Hence the last row of \(h'P_i\) and its determinant agree with
the identity modulo \(T^l\), and \(h'={\varkappa} P_i^{-1}\) on the left
quotient with \({\varkappa}\in \mathsf K_l\). Conversely these are all in the
Fourier box; any vanishing of a projected coefficient is retained.

The source value at the rightmost \(P_A^{-1}\) is
\(\lambda_0(g_Z(A))^{-1}\); the reference has value one on its
rightmost factor by the trivial central character and weighted
\(K_1\) invariance. The test field values at \(Q_i^{-1}\) survive projection as well. In each case the relevant field matrix centralizes
the ordinary coefficient and is a scalar unit modulo \(T\); hence
it normalizes the projector, and the eigenvalue of the type seed
survives. For the test the ratio of these values is its field character evaluated on \(f_*(Z)/f_A(Z)\), where
\(f_*(Z)=Z^2\). The remaining test is evaluated at
\({\varkappa}_i=n(L_i)^{-1}{\varkappa} n(L_i)\). These two arguments agree modulo
\(\mathsf K_{l+1}\). The right ordinary law on \(\mathsf K_b\) shows that their
values divided by \(\psi_h(-\tr(G({\varkappa}_i-I)))\) agree,
including at even \(h\); the product error has depth \(b+l>h\).
The upper root gives \(\psi_h(-L_i)\).
Multiplying the three matrices as in the proof of Lemma~\ref{lem:native-quadratic-resultant} gives the combined linear, upper and Fourier phase
\[
   \psi_h\big((L_i,M_i+L_i p_i)({\varkappa}+{\varkappa}^{-1}-2I)e_1\big).
\]
They have the same value in both integrals, since the rows agree
modulo \(T\) and \({\varkappa}+{\varkappa}^{-1}-2I\) has depth \(2l\). Thus the
comparison keeps the even middle values. The determinants
are units and the Haar factors agree under the right translations.

Returning to \(\psi_K\) and dividing by the reference
factor gives the two indicated field values.
\end{proof}

\subsubsection{Angular sums for quadratic pairs}
\label{sec:quadratic-angular-sums}
\label{sec:shared-matching-quadratic-analytics}

The row construction of Lemma~\ref{lem:native-quadratic-resultant}
also applies when the leading residues agree. Its dual support then
contains several ordinary-character cells. The following notation
retains their complete character values.

\begin{definition}[Angular data for two quadratic types]
\label{def:quadratic-angular-data}
Let \(F=k((T))\) have characteristic two, put \(q=|k|\), and use
the logarithmic character \(\psi_F\) of \eqref{eq:residue-additive}. Write
\(\psi_a(v)=\psi_F(T^{-a}v)\) and \(\Psi(t)=\psi_F(t)\) for \(t\in k\).
Let \(R_X,\tau_Z\) be scalar-minimal ramified quadratic supercuspidals
of common Swan conductor \(2a-1\), with \(a\ge2\), ordinary coefficients
\(T^{-a}X,T^{-a}Z\), and full field characters
\(\chi_E,\vartheta_\tau\). Their uniformizer generators have common
leading residue \(y=\overline{n_X/T}=\overline{n_Z/T}\in k^\times\), where
\[
 g_X(W)=W^2+p_XW+n_X,\qquad g_Z(W)=W^2+p_ZW+n_Z.
\]
Identify their power bases \((1,X)\), \((1,Z)\), and let \(P_2\) be
the radical of the common period-two order. Put \(H_2=1+P_2^a\).
The ordinary characters on \(H_2\) are the trace characters with
coefficients \(M_X,M_Z\) for \(\psi_a\). Set
\[
 \begin{gathered}
 E=F[X],\quad E_Z=F[Z],\quad w=p_X+p_Z=Tl,\quad n_X+n_Z=Tm,\\
 Q=m+lX=g_Z(X)/T,\quad Q'=m+lZ=g_X(Z)/T,\quad e=TQ,\quad e'=TQ',\\
 1\le u=v_E(Q)=v_{E_Z}(Q')<a,\qquad j_{\rm d}=a-u.
 \end{gathered}
\]
For \(\upsilon=q_Z=A+BZ\in U_{E_Z}^{j_{\rm d}}/U_{E_Z}^a\), use
the coefficient lift \(q_X=A+BX\). Multiplication matrices are written
in the identified power bases; in particular
\[
 \begin{gathered}
 M_X=\begin{pmatrix}0&n_X\\1&p_X\end{pmatrix},\quad
 M_Z=\begin{pmatrix}0&n_Z\\1&p_Z\end{pmatrix},\quad M_Q=mI+lM_X,\\
 \mathsf U_X=AI+BM_X,\quad \mathsf U_Z=AI+BM_Z.
 \end{gathered}
\]
Write \(n(h)=I+hE_{12}\), \(V=n(w)\), \(J'=Tl^2n(p_Z)\), and
\(\partial_X=[X]\), \(\partial_Z=[Z]\) for the coefficient maps in
the two fields. Define
\begin{equation}\label{eq:period-angular-original-summand}
 F_+(\upsilon)=\chi_E(q_X)\vartheta_\tau(q_Z)
 \psi_a\left(T[(I+\mathsf U_Z)M_Q]_{21}
       +\tr(M_X(\mathsf U_Z\mathsf U_X^{-1}-I))\right)
\end{equation}
and
\begin{equation}\label{eq:period-angular-dual-summand}
 F_-(\upsilon)=\chi_E(q_X)\vartheta_\tau(q_Z)
 \psi_a\left(T[M_Q(I+\mathsf U_Z^{-1})+J'\mathsf U_Z^{-1}]_{21}
       +\tr(M_X(V\mathsf U_ZV^{-1}\mathsf U_X^{-1}-I))\right).
\end{equation}
Put \(G_{\pm,F}=q^{-u/2}\sum_{\upsilon}F_\pm(\upsilon)\).
Over the unramified quadratic extension \(K/F\), use
\(\psi_{a,K}=\psi_a\circ\Tr_{K/F}\), the residue cardinality
\(Q_k=q^2\), and the two full type characters there, denoted by
\(\lambda_0,\lambda_{\tau,K}\), in the same formulas. Their normalized
sums are \(G_{\pm,K}=Q_k^{-u/2}\sum_{\upsilon}F_{\pm,K}(\upsilon)\).
This notation imposes only the corresponding ordinary character laws;
it does not impose a norm-lift relation on these two characters.
\end{definition}

\begin{lemma}[The equal-rank angular coefficient]
\label{lem:period-equal-rank-angular-cells}
For the data of Definition~\ref{def:quadratic-angular-data}, use the
opposite ordinary Whittaker vectors and the self-dual row measures
in the proof of Lemma~\ref{lem:native-quadratic-resultant}.
For every spectral parameter \(z\in\C\), the equal-rank local coefficient
at \(\psi_a\) is
\begin{equation}\label{eq:period-equal-rank-local-coefficient}
 \gamma(z,R_X\times\tau_Z,\psi_a)
 =q^{(u+2)(z-1/2)}\chi_E(e)^{-1}\vartheta_\tau(e')^{-1}G_{-,F}.
\end{equation}
The same formula over \(K\) is
\[
 Q_k^{(u+2)(z-1/2)}\lambda_0(e)^{-1}
               \lambda_{\tau,K}(e')^{-1}G_{-,K}.
\]
The dual cell function is independent of representatives, and
\(G_{-,F}\) and \(G_{-,K}\) are nonzero.
\end{lemma}
\begin{proof}
We use the row construction in the proof of
Lemma~\ref{lem:native-quadratic-resultant} with the present coefficients. Work first over \(K\), with
\(H_{2,K}=1+P_{2,K}^a\). Put \(M=Tm\), \(L=w\),
\(j_0=\lfloor a/2\rfloor\), and \(l_0=\lceil a/2\rceil\).
We use the same row function
\[
 \Phi((0,1)+v)=
 {\bf1}_{T^{j_0}\OO_K\oplus T^{l_0}\OO_K}(v)
               \psi_{a,K}(Mv_1+Lv_2).
\]
Its Fourier transform has value \(Q_k\psi_{a,K}(b_2)\) on
\((M,L)+(T^{l_0+1}\OO_K,T^{j_0+1}\OO_K)\), and vanishes elsewhere.
The original row cut and the cancellation of its character against
the two ordinary traces give the original integral
\[
 C_H=\vol((N_2\cap H_{2,K})\backslash H_{2,K})>0.
\]
The companion shear is \(M_eV=M_{e'}\). Since \(v_{EK}(e)=u+2\),
the dual Fourier box is
\[
 e+\pp_{EK}^{a+2}=eU_{EK}^{a-u}.
\]
After the left quotient write
\(h=M_{q_X}M_e^{-1}{\varkappa}_a\), with
\({\varkappa}_a\in H_{2,K}\). There are \(Q_k^u\) cells, each of
measure \(C_H\). On the test use \(M_e^{-1}=VM_{e'}^{-1}\).
Then \(V^{-1}\mathsf U_XV\mathsf U_Z^{-1}-I\in P_{2,K}^a\),
and the left upper phase \(\psi_{a,K}(w)\) cancels the Fourier phase
at the identity cell. The phases on an entire cell equal those of
its representative: \(q_X^{-1}e-e\in\pp_{EK}^{a+2}\), so pairing
its variation with \({\varkappa}_a^{-1}-I\) is invisible at \(\psi_{a,K}\).

For the centre \(e=(M,L)^t\), the linear Fourier variation cancels
the two ordinary traces against \(X+Z\). The inverse-matrix remainder
has chain degree at least \(2a+u+2\) on this column, which for
\(u=1\) is \(2a+3\). Apart from the field values at
\(e^{-1},(e')^{-1}\), the remaining row summand is
\begin{equation*}
 \lambda_0(q_X)\lambda_{\tau,K}(q_Z)\,
 \psi_{a,K}\left(\tr(M_Z(V^{-1}\mathsf U_XV\mathsf U_Z^{-1}-I))
             +T\partial_X(Q(1+q_X^{-1}))\right).
\end{equation*}
To identify it with \(F_{-,K}\), put
\(N_X=N_{EK/K}(q_X)\), \(N_Z=N_{KE_Z/K}(q_Z)\).
The upper exponents of the row summand and \(F_{-,K}\) are respectively
\(Tl+T(lA+mB)/N_X\) and \(Tl+T(lA+mB)/N_Z\).
Their trace terms are respectively
\[
 \frac{B(w n_ZB+(Tm+w p_Z)A)}{N_Z},\qquad
 \frac{B(w n_XB+(Tm+w p_X)A)}{N_X}.
\]
Their total difference is exactly
\[
             \frac{(1+A)B(wA+TmB)^2}{N_XN_Z}.
\]
Indeed \(N_X+N_Z=B(wA+TmB)\), and each numerator after combining
over its norm differs from \(wN_i\) by \((1+A)(wA+TmB)\).
For the first layer choose representatives with \(A=1\) or \(B=0\);
the difference then vanishes identically. For general \(u\),
\[
 v_K((1+A)B)\ge j_{\rm d},\qquad
              2v_K(wA+TmB)\ge u+1.
\]
Its valuation is therefore at least \(a+1\), so it is invisible to
\(\psi_{a,K}\) on every representative. This proves the equality of
the complete row summand and \(F_{-,K}\); no quadratic-polynomial
assumption on the character function is made. Constancy on each
ordinary-character cell follows from the two right ordinary laws.
The same calculation over \(F\) gives the base-field summand.

The Fourier volume is \(Q_k\), the determinant weight is
\(Q_k^{(u+2)(z-1)}\), and replacing the sum by \(G_{-,K}\) supplies
\(Q_k^{u/2}\). Their product is \(Q_k^{(u+2)(z-1/2)}\).
Division by the common original volume \(C_H\) gives the stated
coefficient; over \(F\) replace \(Q_k\) by \(q\).
The equal-rank functional equation has a nonzero meromorphic local
coefficient. Since the remaining factors are nonzero, both normalized
sums are nonzero. 
\end{proof}

\begin{lemma}[Inversion of the angular functions]
\label{lem:quadratic-angular-inversion}
For the data of Definition~\ref{def:quadratic-angular-data} and every
\(1\le u<a\),
\begin{equation*}
 F_-(\upsilon)=F_+(\upsilon^{-1})^{-1}.
\end{equation*}
Consequently \(F_+\) is also independent of representatives,
\(G_{-,F}=\overline{G_{+,F}}\), and both sums are nonzero.
The same conclusions hold over \(K\).
\end{lemma}
\begin{proof}
Here the lift of \({\upsilon}^{-1}\) from \(Z\) to \(X\) uses its coefficients in \((1,Z)\). Writing \(x=q_X\), this lift is
\(x'=x^{-1}L\), where
\[
             L=1+B^2 TQ/N_{E_Z/F}(q_Z)\in U_E^a .
\]
Indeed \(N(q_Z)q_Z^{-1}=A+p_ZB+BZ\), and multiplication by
\(A+BX\) after lifting gives \(N(q_Z)+B^2T(m+lX)\).
The field weight at the inverted argument therefore differs from
the inverse field weight by \(\chi_E(L)\). Both upper exponents
are \(w+(wA+Tm B)/N(q_Z)\), as follows from their 21-entries
in \eqref{eq:period-angular-original-summand} and \eqref{eq:period-angular-dual-summand}. For the right trace term in \(F_+\) at \({\upsilon}^{-1}\), use
\(M_{{\upsilon}}^{-1}M_x M_L^{-1}\). The last field factor belongs to
\(H_2\) and its ordinary value cancels \(\chi_E(L)\). Conjugation
by \(M_x\) preserves the ordinary trace against \(M_X\), and its
additive character of \(H_2\) has order two. Thus the value on
\(M_{\upsilon}^{-1}M_x\) equals the value on \(M_{\upsilon}M_x^{-1}\).
Conjugating \(M_{\upsilon}\) by \(V\) causes no further trace:
\(V\mathsf U_ZV^{-1}+\mathsf U_Z=wB(I+p_XE_{12})\), whose trace
against \(\mathsf U_X^{-1}M_X\) vanishes. This proves the identity without any half-depth
restriction. The identity and the representative independence of \(F_-\) also prove representative independence for \(F_+\). All field arguments belong to principal units, so their character values have absolute value one. Summing the inversion identity therefore gives the asserted conjugacy of the normalized sums; the equal-rank coefficient lemma gives nonvanishing.
\end{proof}

\begin{lemma}[The first angular layer]
\label{lem:quadratic-first-angular-layer}
In Definition~\ref{def:quadratic-angular-data}, suppose \(u=1\),
equivalently \(l\in\OO_F^\times\) and \(m\in T\OO_F\).
Represent the quotient by \(q_Z=1+tz_Z\), \(t\in k\), with
\(z_Z=T^{(a-1)/2}\) for odd \(a\) and
\(z_Z=T^{(a-2)/2}Z\) for even \(a\); define \(z_X\) in the same way.
Write \(F_\pm(t)=F_\pm(1+tz_Z)\) and put
\[
 \kappa=\begin{cases}\bar l,&a\text{ odd},\\
                     \bar l\,y,&a\text{ even}.\end{cases}
\]
Both functions are nondegenerate quadratic refinements with polar
character \(\Psi(\kappa tt')\). They satisfy
\(F_+(t)^2=\Psi(\kappa t^2)\), \(F_-(t)=F_+(t)^{-1}\), and
\[
 |G_{\pm,F}|=1,\qquad G_{-,F}=G_{+,F}^{-1}.
\]
\end{lemma}
\begin{proof}
The difference of the exponents is
\(T\partial_Z(Q'(q_Z+q_Z^{-1}))\), where \(\partial_Z=[Z]\).
In fact for \(q_Z=A+B Z\),
\(V\mathsf U_Z V^{-1}+\mathsf U_Z=wB(I+p_X E_{12})\) and the associated trace against
\(\mathsf U_X^{-1}M_X\) vanishes. In the 21-entries the contribution of
\(J'\mathsf U_Z^{-1}\) cancels the change of \(p_X\) to \(p_Z\), giving the
stated field formula. The two field squares in \(F_+(t)^2\) lie in \(U^a\),
so their values are given by the ordinary traces. For odd \(a\) their coefficient follows from
\(p_X+p_Z=Tl\). For even \(a\) it follows from
\(\Tr(X^3)+\Tr(Z^3)
\equiv w n_Z\bmod T^3\), using
\(\Tr(X^3)=p_X^3+p_X n_X\).
The difference exponent gives this same character since
\(q_Z+q_Z^{-1}=t^2z_Z^2/(1+t z_Z)\) and \(v_{E_Z}(Q')=1\).
Consequently \(F_-=F_+^{-1}\) pointwise.

To compute the polar character, observe first that the additive part of \(F_+\) is linear for odd
\(a\). For even \(a\), with \(B=T^{(a-2)/2}t\), direct substitution
gives \(w^2B+w n_X B^2\bmod T^{a+1}\): the denominator
\(N_X(1+BX)\) differs from one at depth \(\ge a/2\), and the
numerator it divides, \(B(Tm+wp_X+w n_XB)\), has depth at least
\(a/2+1\). Thus this entire part is additive. Polarizing either
field factor requires its ordinary value at
\(1+t t'z_X^2/(1+(t+t')z_X)\); for the test field the corresponding element is \(1+t t'z_Z^2/(1+(t+t')z_Z)\).
For \(a\ge3\) the denominator correction after multiplication by
the ordinary coefficient's uniformizer has field depth at least
\(3(a-1)+1>2a\). At \(a=2\) its first possible degree is four: its
leading residue is a scalar multiple of \(T^2\), of quadratic trace
zero, and the higher-depth remainder has trace in \(T^3\).
Hence polarizing gives the displayed \(\kappa\) in both parity cases.
Set \(G_\pm=q^{-1/2}\sum_{t\in k}F_\pm(t)\). Nondegeneracy gives
\(|G_\pm|=1\) by character orthogonality and \(G_-=G_+^{-1}\).
\end{proof}

\subsubsection{Agreeing ordinary characters}

\begin{lemma}[A common presentation for agreeing ordinary characters]
\label{lem:period-common-ordinary-presentation}
Let \(X,Z\) be uniformizer generators of ramified quadratic type fields \(E=F[X]\), \(E_Z=F[Z]\), with ordinary coefficients \(T^{-a}X,T^{-a}Z\), \(a\ge1\), for the same additive character. Identify the companion bases \((1,X)\), \((1,Z)\), and let \(P_2\) be the radical of their common period-two order. Let \(g_Z\) be the monic quadratic polynomial of \(Z\). If \(u=v_E(g_Z(X)/T)\ge a\), including vanishing polynomial defect, the subgroups \(E_Z^\times(1+P_2^a)\) and \(E^\times(1+P_2^a)\) coincide, and the two ordinary characters agree on \(1+P_2^a\). Restricting the full inducing character of the \(Z\)-type on this common group to \(E^\times\) gives its common-field label, including the ordinary correction from the change of presentation.
\end{lemma}
\begin{proof}
The trace-annihilator of \(P_2^a\) for \(\psi_F\) is
\(P_2^{1-a}\). Thus the two ordinary characters agree exactly when
\(M_Z-M_X\in P_2^{a+1}\). Write the two polynomials as in
Definition~\ref{def:quadratic-angular-data}. The coefficient difference
is a last column, and this condition is equivalent to
\[
 v_F(n_X+n_Z)\ge\lceil a/2\rceil+1,\qquad
 v_F(p_X+p_Z)\ge\lfloor a/2\rfloor+1.
\]
Since \(u=\min(2v_F(m),1+2v_F(l))\), these inequalities say
\(u\ge a\), also when a defect coefficient vanishes. The same
calculation applies after unramified extension. For every invertible \(b_0+b_1X\) the matrices for this
element and \(b_0+b_1Z\) differ relatively by \(P_2^a\), by the
valuation formula for \(b_0+b_1X\). Hence
\(E_Z^\times(1+P_2^a)=E^\times(1+P_2^a)\) as subgroups, and the
ordinary characters coincide by the trace-annihilator calculation.
Restrict the inducing character of the \(Z\)-type on this \emph{same}
group to \(E^\times\), obtaining its common-field label
\(\lambda\). Its value at a proposed field element includes the
ordinary character of the relative \(1+P_2^a\) correction.

We check that this correction commutes with unramified norm
transfer of labels. Let \(M/F\) be unramified of degree \(m\).
Give the \(Z\)-group over \(M\) its ordinary character for
\(\psi_F\circ\Tr_{M/F}\) and the field label
\[
 y\longmapsto(-1)^{(m-1)v_{ME_Z}(y)}
          \lambda_Z(N_{ME_Z/E_Z}y),
\]
where \(\lambda_Z\) is the original field label. These prescriptions
agree on \(U_{ME_Z}^a\) by linearizing the norm there.
For \(c=b_0+b_1 X\ne0\) over \(M\), put \(y=b_0+b_1Z\) and
write \(c=(1+L)y\) in multiplication matrices. Then
\(v_{ME}c=v_{ME_Z}y\) and \(L\in P_{2,M}^a\), the extended
chain ideal. In the product of the conjugates of \(c\), moving
the conjugates of \(y\) to the right conjugates the increments
by products of \(Z\)-multipliers. These preserve the chain
ideals and centralize \(M_Z\). Thus for
\(R=(N_{ME/E}c)(N_{ME_Z/E_Z}y)^{-1}\) in matrices we have
\[
 \tr\bigl(T^{-a}M_Z(R-I)\bigr)
 \equiv \Tr_{M/F}\tr(T^{-a}M_Z L)\pmod{\pp_F}.
\]
Indeed products of two increments have degree at least \(2a\),
and \(M_Z\) has degree one. The ordinary correction on \(R\)
is precisely the one on \(1+L\) over \(M\). Hence the transferred
character at \(c\) is
\((-1)^{(m-1)v_{ME}c}\lambda(N_{ME/E}c)\), including the
uniformizer value. Only the unramified extensions enter these
norms.
\end{proof}

\section{Unramified quadratic tests at integral depth}\runningguide{Part \thepart\quad\S\thesection\qquad Unramified quadratic tests at integral depth}
\label{sec:distinct-leading-comparison}

We use the canonical pairs of Definition~\ref{def:integral-quartic-pairs}
and the companion vectors of Lemmas~\ref{lem:integral-unramified-companion-vector}
and~\ref{lem:integral-period-two-companion-vector}. The comparisons
below treat unequal depths and disjoint leading residues.

\subsection{Disjoint leading residues at a common positive depth}

\subsubsection{Odd common depth}

\begin{theorem}[Nonmatching quadratic tests at odd common depth]
\label{thm:odd-nonmatching-quadratic}
Let $F=k((T))$ have characteristic two and let $K/F$ be unramified
quadratic. Let $(\pi,\Sigma_\pi)$ be a canonical quartic pair of
integral depth $m>0$ as in Definition~\ref{def:integral-quartic-pairs},
and assume that $m$ is odd.
Let $\tau_\eta$ have Weil parameter
$\rec_{2,F}(\tau_\eta)=\Ind_{W_K}^{W_F}\eta$, where $\eta$ has Swan
conductor $m$ and leading residue outside $k$.  Suppose its quadratic
Frobenius orbit is disjoint from the leading orbit of $\Gamma$ in
the first case, or of $\xi$ in the second case.  Then
\[
 \begin{aligned}
 L(s,\pi\times\tau_\eta)
   &=L(s,\Sigma_\pi\otimes\rec_{2,F}(\tau_\eta)),\\
 \eps(s,\pi\times\tau_\eta,\psi)
   &=\eps(s,\Sigma_\pi\otimes\rec_{2,F}(\tau_\eta),\psi)
 \end{aligned}
\]
for every $s$ and every nontrivial additive character $\psi$.
Both Euler factors, including the dual factors, are one, and the
tensor Swan conductor is $8m$.
\end{theorem}

\begin{proof}
Write $m=2\ell-1$.
Choose an ordinary coefficient $x=T^{-m}X$ for $\eta$, with
$X\in\OO_K^\times$.  In the unramified quartic case choose
a cyclic ordinary coefficient $H\in L$ for $\Gamma$.
If the leading residue is quadratic, extend its last-graded
$K$-scalar character to $K^\times$ and remove its norm pullback.
Repeating this at lower depths gives
$\Gamma=\lambda(\xi\circ N_{L/K})$, with $h_0=\Sw(\lambda)<m$,
where the first remaining leading coefficient is outside $k_2$,
or $\lambda$ is regular tame.
For tame $\lambda$ one may take $H=C+c_{\mathrm{aux}}$, where
$C$ is an ordinary coefficient of $\xi$ and
$c_{\mathrm{aux}}\in\OO_L^\times$ has quadratic residue
degree over $k_2$.  This integral addition is invisible on
$U_L^\ell$ and supplies only the cyclic basis.
In the period-two case let $E/K$, $\beta_0$, and $\lambda_0$ be the
minimal field, parameter, and quasi-character of $\Pi_0$.
Choose an ordinary coefficient $C$ of $\xi$ and put
$H=C+\beta_0$ and $\xi_E=\lambda_0(\xi\circ N_{E/K})$.
In either case put
\[
 \begin{gathered}
 A=T^mH,\qquad \Phi(Z)=\det_F(Z-A),\\
 g_X(Z)=(Z-X)(Z-X^\sigma),\qquad
 \rho=g_X(A),\qquad B_\Phi=\Phi(X).
 \end{gathered}
\]
We use the cyclic basis $(1,A,\rho,A\rho)$ and the quadratic basis
$(1,X)$.  Disjointness of the leading orbits makes the reductions
of $\Phi$ and $g_X$ coprime.  Hence $B_\Phi$ is a unit and the
integral Bezout identity gives $\rho\in\OO_F[A]^\times$.

Take the
value-one canonical ordinary Whittaker vector $W_4$ and the
value-one quadratic vector $W_2$ with the opposite generic character.
At odd $m$ their ordinary groups are $\mathsf K_\ell^{(4)}$ and
$\mathsf K_\ell^{(2)}$.  Lemma~\ref{lem:integral-period-two-companion-vector} covers every
period-two \(r_0<2m\). For a repeated unramified coefficient use
Lemma~\ref{lem:integral-unramified-companion-vector}, including its
regular tame lower type.
For degree-four leading residue the odd maximal unramified type
is one-dimensional.

These vectors are independent of the chosen monic quadratic
polynomial in the cyclic basis.  Indeed, if
$g_t(Z)=Z^2+p_tZ+n_t$ and $g_X-g_t=u_{g,0}+u_{g,1}Z$, the exact basis
change is
\[
 \begin{pmatrix}
 1&0&u_{g,0}&u_{g,1}n_t\\
 0&1&u_{g,1}&u_{g,0}+u_{g,1}p_t\\
 0&0&1&u_{g,1}\\
 0&0&0&1
 \end{pmatrix}.
\]
It preserves the complete flag, and its simple-root sum is
$u_{g,1}+u_{g,1}=0$.  Thus it changes no generic scalar.  The ordinary
projector is intrinsic to $\OO_F[A]$.  At odd top its block
Gauss decomposition is the upper cross-root probability average:
the other factors act ordinarily, their product errors have
depth $2\ell=m+1$, and left genericity gives $W_4(1)=1$.

We apply the JPSS functional equation \cite[pp.~387,391]{JPSS}
with self-dual additive measure for $\psi_m$ and the same
quotient measure in both integrals.  Put
$e_1=(1,0)^t$ and $\mathbf r_2=(0,1)$.
The companion blocks satisfy
$A_{21}=e_1\mathbf r_2$ and
$A_{12}=\operatorname{col}(B_\Phi)\mathbf r_2$.
The right upper roots at depth $\ell$ in the original integral
force $\mathbf r_2g\equiv\mathbf r_2\pmod{T^\ell}$.
The quadratic support $N_2K^\times \mathsf K_\ell^{(2)}$ then gives
$g\in N_2\mathsf K_\ell^{(2)}$.  The opposite ordinary characters cancel,
so the original integral is
\[
 C_0=\vol
       ((N_2\cap \mathsf K_\ell^{(2)})\backslash \mathsf K_\ell^{(2)}).
\]

For the dual integral use $g_\vee=w_2g^{-t}$ and
$\mathbf c=-x_{\mathrm{RS}}^t$.  Direct multiplication gives
\[
 w_4
 \begin{pmatrix}g&0&0\\x_{\mathrm{RS}}&1&0\\0&0&1\end{pmatrix}^{-t}
 \diag(I_2,w_2)
 =P_0(g_\vee)n_+(\mathbf c\mathbf r_2),
 \qquad P_0(H_2)=\begin{pmatrix}0&I_2\\H_2&0\end{pmatrix}.
\]
There is no $g_\vee$-dependent column Jacobian, and the determinant
weight is $|\det g_\vee|^s$.  The right lower-left roots $e_1y$
at depth $\ell$ force $\mathbf c\in(T^\ell\OO_F)^2$.
Right genericity removes this column, whose self-dual volume is
$q^{m+1-2\ell}=1$.  The other lower-left roots give
\[
 g_\vee^{-1}e_1
       \equiv\operatorname{col}(B_\Phi)\pmod{T^\ell}.
\]
Write $g_\vee=nT^u j$ by quadratic support, with
$j\in J_0=M_{\OO_K^\times}\mathsf K_\ell^{(2)}$.
The left generic characters cancel on $n$, and $n^{-1}e_1=e_1$.
The minimum entry valuation of $g_\vee^{-1}e_1$ is therefore
$-u$.  Since $B_\Phi$ is a unit, the congruence forces $u=0$.
This determines the annulus directly, without a conductor input.

The remaining representatives are $M_z$,
$z\in\OO_K^\times/U_K^\ell$, and their condition is
$z^{-1}\equiv B_\Phi\pmod{T^\ell}$.  Exactly one coset remains,
represented by $M_{B_\Phi^{-1}}$; its volume is $C_0$, and its
determinant weight is one.  Since $W_2(M_z)=\eta(z)$, cancellation
of $C_0$ gives the epsilon factor.  To identify its argument,
divide
\[
 \Phi=g_X^2+(a_{g,0}+a_{g,1}Z)g_X+b_{g,0}+b_{g,1}Z.
\]
Multiplication by $\rho$ has matrix
\[
 M_\rho=
 \begin{pmatrix}0&M_{B_\Phi}(I+a_{g,1}E_{12})\\I&V\end{pmatrix},
 \qquad V_{21}=a_{g,1}.
\]
The product $P_0(M_{B_\Phi^{-1}})M_\rho$ is upper unipotent with
two equal simple-root entries $a_{g,1}$, hence generic character
one. Hence, for every $s$,
\begin{equation}
 \eps_F(s,\pi\times\tau_\eta,\psi_m)
       =W_4(M_\rho^{-1})\eta(B_\Phi)^{-1}.
 \label{eq:odd-nonmatching-unit-coefficient}
\end{equation}
The unequal supercuspidal ranks give both automorphic Euler
factors equal to one.

For the field-unit action, $\rho$
commutes with $A$ and is a unit of $\OO_F[A]$, it normalizes
the ordinary group and fixes its character.  It therefore
commutes with the ordinary projector.  For degree-four leading
residue its action on the one-dimensional type is $\Gamma(\rho)$.
For repeated-quadratic residue,
$\bar\rho=g_{\bar X}(\bar t)\in k_2^\times$, so it is scalar on the
lower residue representation.  The tame Green central character
and the odd lower simple type give their prescribed values.
At even lower Swan conductor $h_0=2e$, conjugation by $\rho$
commutes with the lower coefficient, so
\[
 \tr(\beta\rho Z\rho^{-1})
       =\tr(\beta Z).
\]
Its scalar residue fixes the lower middle quotient.  The
subtracted ordinary traces cancel exactly, and the remaining
product errors have depth $2e+D>h_0$, where $D=m-h_0>0$.
Thus there is no affine character in the normalized Heisenberg
action.  Its normalized field action is the identity, with the
scalar $\Gamma(\rho)$ retained.  The determinant-one
extension on the odd residue torus fixes the residue normalization.

For period two, $U_E^1\subset H_4^1$ acts by the $\xi_E$.
In the Schr\"odinger model used in
\eqref{eq:adjacent-odd-normalizer}, a residue unit
$a\in k_2^\times$ acts by
\[
 f(v)\longmapsto f((a/a^\sigma)^{-1}v).
\]
Every permutation cycle has odd length, so its determinant is one.
This is the unique determinant-one implementation, since the
dimension $q^2$ is coprime to the odd residue-group order.
It fixes the constant generic vector $q^{-1}$.
Consequently \eqref{eq:odd-nonmatching-unit-coefficient} equals
\[
 \mathcal C=
 \begin{cases}
 \Gamma(\rho)^{-1}\eta(B_\Phi)^{-1},&d=4,\\
 \xi_E(\rho)^{-1}\eta(B_\Phi)^{-1},&d=2.
 \end{cases}
\]
No uniformizer normalizer enters the displayed automorphic factor.

On the Weil side, put
$g(Z)=(Z-x)(Z-x^\sigma)$ and $f(Z)=\det_F(Z-H)$, so
$\rho=T^{2m}g(H)$ and $B_\Phi=T^{4m}f(x)$.
For $d=4$, Mackey decomposition gives the two inductions from $L$
with labels $\Gamma(\eta\circ N_{L/K})$ and
$\Gamma(\eta^\sigma\circ N_{L/K})$.
Their ordinary coefficients are $H+x$ and $H+x^\sigma$, both
of Swan conductor $m$.  The odd-conductor Tate integral has one
stationary coset and no middle sum.  Its two evaluations multiply to
\[
 \Gamma(g(H))^{-1}\eta(f(x))^{-1}q^{8m(1/2-s)}.
\]
Their additive phases cancel because
$\Tr_{L/F}(2H+x+x^\sigma)=0$.
The two unramified induction constants multiply to one.

For $d=2$, put $R_0=\rec_{2,K}(\Pi_0)$.
The two Mackey terms are induced from
$R_0\otimes\xi\eta$ and $R_0\otimes\xi\eta^\sigma$.
For the range $2m>r_0$, the rank-two Godement--Jacquet evaluation \cite{GJ} gives the following. For a quasi-character $\chi$ of odd Swan conductor
$m$, with ordinary coefficient $c$, the period-two hereditary
radical satisfies
\[
 (\frP^j)^\perp=\frP^{1-j},\qquad
 \vol(\frP^j)=Q^{1-2j},
 \qquad Q=q^2.
\]
We use the Schwartz function supported on $1+\frP^{m+1}$
with value
$\psi_K(-\tr((\beta_0+c)Y))$ at $1+Y$.
Its Fourier transform is
\[
 Q^{-2m-1}\psi_K(\tr Z)
       1_{\beta_0+c+\frP^{-m}}(Z).
\]
The support is $(\beta_0+c)(1+\frP^m)$, and
$m\ge(r_0+1)/2$ makes the minimal type ordinary there.
The inverse correction in its ordinary character has hereditary
depth $2m-r_0\ge1$, hence trace in $T\OO_K$.
Its complete character therefore cancels in the dual integral.
Writing $m=2a+1$, choose a lattice shift
$\varpi_{\mathfrak A}^2=T$ and representatives
$Y=T^a\varpi_{\mathfrak A}\diag(u,v)$,
$u,v\in k_2$.
They have trace zero and
$\det(1+Y)=1+T^muv$.

The scalar determinant character leaves
exactly $\psi_K(c\det Y)$, so the exact normalized sum is
\[
 Q^{-1}\sum_{u,v\in k_2}
       \Psi_K(\overline{T^mc}\,uv)=1.
\]
Its unnormalized integral is $Q^{-2m}$.
The dual determinant weight is $Q^{2m(3/2-s)}$.
Cancelling the original volume gives
\[
 \eps_K(s,\Pi_0\otimes\chi,\psi_K)
  =\lambda_0(\beta_0+c)^{-1}
    \chi(N_{E/K}(\beta_0+c))^{-1}
    \psi_K(\Tr_{E/K}\beta_0)
    Q^{2m(1/2-s)}.
\]
Rank-two local Langlands transfers this standard factor to
$R_0\otimes\chi$.  Apply it to $\chi=\xi\eta$ and
$\chi=\xi\eta^\sigma$.  The two trace phases cancel.
The induction constants, each raised to rank two, have product one.
Using
\[
 f(x)=N_{E/K}(H+x)\,N_{E/K}(H+x^\sigma)^\sigma
\]
gives the product
\[
 \xi_E(g(H))^{-1}\eta(f(x))^{-1}q^{8m(1/2-s)}.
\]
The norm-polynomial identity also holds when $E/F$ is not Galois,
by using the conjugate $K$-embedding in the second factor.

Changing $\psi_F$ to $\psi_m$ converts these two Weil formulas
exactly into $\mathcal C$.  Indeed
$\det\Sigma_\pi(T)=-\Gamma(T)$ for $d=4$,
$\det\Sigma_\pi(T)=\xi_E(T)$ for $d=2$, and
$\omega_{\tau_\eta}(T)=-\eta(T)$.
The determinant covariance has exponents two and four, so the
signs cancel and the uniformizer values replace $g(H),f(x)$
by $\rho,B_\Phi$.  Its absolute-value factor cancels
$q^{8m(1/2-s)}$.
Every Mackey constituent has positive break $m$; hence the Weil
tensor and its dual have no inertia invariants and have Swan
conductor $8m$.
Finally, for $\psi=\psi_m(b_\psi\,\cdot)$, both epsilon factors are
\[
 \mathcal C\,
 \omega_\pi(b_\psi)^2\omega_{\tau_\eta}(b_\psi)^4
             |b_\psi|_F^{8(s-1/2)}.
\]
The established determinant and central-character equality therefore proves
the comparison for every additive character.  Replacing each field label by
its contragredient label and using the dual tensor gives the dual comparison.
\end{proof}

\begin{remark}
At a positive integral scalar minimum, a quadratic test with
scalar leading coefficient reduces to an unequal-break pair.
Choose an $F$-quasi-character cancelling its last-graded scalar
character and twist the quartic representation reciprocally.
The test break decreases, whereas the quartic leading coefficient
changes by an element of $k$ and remains non-scalar of the same
degree.  This reciprocal twist introduces no local-factor multiplier:
the determinant characters cancel in both JPSS integrals and in
the Weil tensor product.
For a repeated-quadratic quartic leading residue and a test with
non-scalar quadratic leading residue, equality of the leading orbit permits the choice of the conjugate inducing
label for which $\zeta=\xi\eta$ has Swan conductor below $m$.
This is precisely one of the matching families already proved.
Theorem~\ref{thm:odd-nonmatching-quadratic} treats the disjoint
orbits at odd common depth; it asserts no comparison for the
unequal-break pairs or the other scalar minima.
\end{remark}

\subsubsection{Even common depth}

\begin{theorem}[Nonmatching quadratic tests at even common depth]
\label{thm:even-nonmatching-quadratic}
Let \(F=k((T))\) have characteristic two and let \(K/F\) be
unramified quadratic. Let \((\pi,\Sigma_\pi)\) be a canonical quartic
pair of integral depth \(m>0\) as in
Definition~\ref{def:integral-quartic-pairs}, and assume that \(m\)
is even.
Let \(\tau_\eta\) have parameter
\(\rec_{2,F}(\tau_\eta)=\Ind_{W_K}^{W_F}\eta\), where \(\eta\) has
Swan conductor \(m\) and leading residue in \(k_2\setminus k\).
Suppose its quadratic Frobenius orbit is disjoint from the leading
orbit of \(\Gamma\) or \(\xi\), respectively. Then
\[
 \begin{aligned}
 L(s,\pi\times\tau_\eta)
   &=L(s,\Sigma_\pi\otimes\rec_{2,F}(\tau_\eta)),\\
 \eps(s,\pi\times\tau_\eta,\psi)
   &=\eps(s,\Sigma_\pi\otimes\rec_{2,F}(\tau_\eta),\psi)
 \end{aligned}
\]
for every \(s\) and every nontrivial additive character \(\psi\).
Both Euler factors, including the dual factors, are one, and the
tensor Swan conductor is \(8m\).
\end{theorem}

\begin{definition}[Notation for the even-depth comparison]
\label{def:even-common-data}
For the data of Theorem~\ref{thm:even-nonmatching-quadratic}, use the following notation.
Write \(m=2\ell\) and \(b=\ell+1\).
Choose the ordinary coefficients exactly as in the proof of
Theorem~\ref{thm:odd-nonmatching-quadratic}:
\(x=T^{-m}X\) for \(\eta\), and a cyclic \(H\) for the quartic type.
For an unramified quartic type with repeated quadratic leading
residue, the successive \(K\)-scalar cancellation gives
\[
 \Gamma=\lambda(\xi\circ N_{L/K}),\qquad
 h_0=\Sw(\lambda)<m.
\]
Its remaining leading coefficient is outside \(k_2\), or \(\lambda\)
is regular tame. If \(\lambda\) is regular tame, the integral auxiliary
addition makes \(H\) cyclic and changes no ordinary character.
For period two, retain the minimal field \(E/K\), parameter
\(\beta_0\), and field quasi-character \(\lambda_0\), and put
\[
 H=C_\xi+\beta_0,\qquad
 \xi_E=\lambda_0(\xi\circ N_{E/K}).
\]
Write \(\Xi_\pi=\Gamma\) in the unramified quartic case and
\(\Xi_\pi=\xi_E\) in the period-two case. Set
\[
 \begin{gathered}
 A=T^mH,\qquad \Phi(Z)=\det_F(Z-A),\qquad
 g_X(Z)=(Z-X)(Z-X^\sigma),\\
 \rho=g_X(A),\qquad B_\Phi=\Phi(X),\\
 f(Z)=\det_F(Z-H),\qquad g(Z)=(Z-x)(Z-x^\sigma).
 \end{gathered}
\]
We use the quartic cyclic basis \((1,A,\rho,A\rho)\) and the quadratic
basis \((1,X)\). Disjointness of the leading orbits is
\begin{equation}
\gcd(\bar\Phi,(Z-a)(Z-a^\sigma))=1,\qquad a=\bar X,
\label{eq:even-nonmatching-1}
\end{equation}
so the integral Bezout identity gives
\(\rho\in\OO_F[A]^\times\) and
\(B_\Phi\in\OO_K^\times\). Put
\begin{equation}
\mathcal C=\Xi_\pi(\rho)^{-1}\eta(B_\Phi)^{-1}.
\label{eq:even-nonmatching-3}
\end{equation}
All field values in this proof are values of the complete
quasi-characters.
\end{definition}

\begin{lemma}[The complete field scalar]
\label{lem:even-field-normalization}
For the data of Definition~\ref{def:even-common-data}, let \(M\)
denote the quartic type field \(L\) or \(E\). Then
\[
\begin{split}
 &\Xi_\pi((H+x)(H+x^\sigma))^{-1}
   \eta(N_{M/K}(H+x))^{-1}
   \eta^\sigma(N_{M/K}(H+x^\sigma))^{-1}\\
 &\hspace{25mm}=
 \mathcal C\,\omega_\pi(T)^{2m}\omega_{\tau_\eta}(T)^{4m}.
\end{split}
\]
After multiplication by \(q^{8m(1/2-s)}\), the change from
\(\psi_F\) to \(\psi_m\) reduces this scalar to \(\mathcal C\).
\end{lemma}
\begin{proof}
Let \(P_H(Z)\in K[Z]\) be the quadratic characteristic polynomial
of \(H\) over \(K\). The norm identity
\(f=P_HP_H^\sigma\) holds before reduction modulo \(T\), including
when \(M/K\) is inseparable. In characteristic two,
\(N_{M/K}(H+x)=P_H(x)\), and hence
\[
 \eta(P_H(x))^{-1}
 \eta^\sigma(P_H(x^\sigma))^{-1}
 =\eta(P_H(x)P_H^\sigma(x))^{-1}
 =\eta(f(x))^{-1}.
\]
The two \(\Xi_\pi\)-values multiply to
\(\Xi_\pi(g(H))^{-1}\). For the period-two type this retains
both \(\lambda_0\) and \(\xi\circ N_{E/K}\), since their product
is the complete field character \(\xi_E\).
The exact polynomial scalings are
\[
 \rho=T^{2m}g(H),\qquad B_\Phi=T^{4m}f(x).
\]
Thus the product on the left is
\(\mathcal C\Xi_\pi(T)^{2m}\eta(T)^{4m}\).

The central characters of the constructed types already equal the determinants of their candidate Weil representations. In particular
\begin{equation*}
\omega_\pi(T)^2=\Xi_\pi(T)^2,\qquad
 \omega_{\tau_\eta}(T)^4=\eta(T)^4.
\end{equation*}
The quartic sign \(\pi_\Gamma(TI_4)=-\Gamma(T)I\) is retained; it disappears here because its exponent is \(2m\). The quadratic unramified type sign also disappears to exponent \(4m\). The determinant of the tensor candidate is \(\omega_\pi^2\omega_{\tau_\eta}^4\).

Changing \(\psi_F\) to \(\psi_m\) multiplies a rank-eight
factor of this determinant by
\[
 \omega_\pi(T)^{-2m}\omega_{\tau_\eta}(T)^{-4m}
 |T^{-m}|_F^{8(s-1/2)}.
\]
This cancels the uniformizer monomial and the spectral factor
\(q^{8m(1/2-s)}\), as asserted.
\end{proof}

\begin{lemma}[Reduction to the finite middle representations]
\label{lem:even-common-jpss}
For the data of Definition~\ref{def:even-common-data}, the original
and dual integrals have determinant of absolute value one on their
support. Their quotient is independent of the spectral parameter.
After division by the complete field scalar \(\mathcal C\), it is
the finite Whittaker pairing of the normalized middle representations:
the pairing sums the products of their matrix coefficients over
\(M_2(k)\), with unnormalized counting measure.
\end{lemma}
\begin{proof}
\noindent\proofstep{1}{Ordinary vectors and middle operators}\hypertarget{proofstep:966458}{} 
For each quartic candidate there is a canonical Whittaker vector \(v_4\) with functional \(\mathcal L_4(v_4)=1\), whose right character on \(\mathsf K_b^{(4)}\) is
\begin{equation}
{\varkappa}\longmapsto\psi_F(T^{-m}\tr(A({\varkappa}-I))),
\label{eq:even-nonmatching-7}
\end{equation}
and whose right character on \(N_4\cap \mathsf K_\ell^{(4)}\) is the prescribed generic character for \(\psi_m\). Let \(v_2\) be the normalized quadratic Whittaker vector with opposite generic character and ordinary coefficient \(G=M_X\). Its compact Whittaker support is \(N_2K^\times \mathsf K_\ell^{(2)}\).

On the ordinary spaces define, with arbitrary integral residue lifts,
\begin{equation}
\mathsf D_C(Y)=
 \psi_F(-T^{-\ell}\tr(A\widetilde Y))\,
 \pi(1+T^\ell\widetilde Y),\qquad C=\bar A,
\label{eq:even-nonmatching-8}
\end{equation}
In rank two use the same lift convention and put
\[
 \mathsf D_a(Y)=
 \psi_F(-T^{-\ell}\tr(G\widetilde Y))\,
 \tau_\eta(1+T^\ell\widetilde Y).
\] These are independent of the lifts and satisfy
\begin{equation}
\mathsf D_C(Y)\mathsf D_C(Z)
 =\Psi(\tr(CYZ))\mathsf D_C(Y+Z).
\label{eq:even-nonmatching-9}
\end{equation}
The vectors are fixed by \(\mathsf D_C(U)\) and \(\mathsf D_a(U_2)\) for strictly upper triangular \(U,U_2\).

 For an unramified quartic type use Lemma~\ref{lem:integral-unramified-companion-vector};
for period two use Lemma~\ref{lem:integral-period-two-companion-vector}.
Their probability projectors retain the full ordinary and middle
actions, including the regular tame lower type and \(D=0\).

The neutral monic-polynomial change of basis in the proof of
Theorem~\ref{thm:odd-nonmatching-quadratic} transports these vectors
to the present companion polynomial. Its two possible simple-root
entries are equal, so its generic value is one. The order remains
\(\OO_F[A]\), and the ordinary probability projector is intrinsic.
No condition on a residual test conductor is required for this transport.

The generic projection at the middle digit is
\(q^{-6}\sum_{U\in\mathfrak n_4(k)}\mathsf D_C(U)\), and in rank two it is \(q^{-1}\sum_{U_2\in\mathfrak n_2(k)}\mathsf D_a(U_2)\). The cited type results prove that the Whittaker value of these projected vectors is one; existence is not being inferred from a formal alternating form. The ordinary lift errors have depth at least \(2\ell+1=m+1\), proving lift independence. Multiplication gives \eqref{eq:even-nonmatching-9}. Since \(C\) is upper Hessenberg with each subdiagonal entry one, the ordinary trace on a strictly upper matrix is its simple-root sum, which proves the asserted fixed-vector law. 

\noindent\proofstep{2}{The Rankin--Selberg quotient}\hypertarget{proofstep:969172}{} 
Let \(J,V_0\) be the integral blocks specified by
\[
 \Phi=g_X^2+(a_{g,0}+a_{g,1}Z)g_X+b_{g,0}+b_{g,1}Z,
 \qquad V_0=I+a_{g,1}E_{12},
\]
\begin{equation}
\begin{gathered}
M_\rho=\begin{pmatrix}0&M_{B_\Phi}V_0\\I&J\end{pmatrix},
 \qquad J_{21}=a_{g,1},\qquad
 P_0(H)=\begin{pmatrix}0&I\\H&0\end{pmatrix},\\
 N=P_0(M_{B_\Phi^{-1}})M_\rho
   =\begin{pmatrix}I&J\\0&V_0\end{pmatrix}.
\end{gathered}
\label{eq:even-nonmatching-11}
\end{equation}
For \(Y\in M_2(k)\), put
\(\mathcal Z(Y)=\bar N^{-1}\diag(0,Y)\bar N\).
Let
\[
U_C(\bar\rho)=\Xi_\pi(\rho)^{-1}\pi(M_\rho),
 \qquad
 \mathsf S_a(\bar B_\Phi)=\eta(B_\Phi)^{-1}\tau_\eta(M_{B_\Phi})
\]
on the finite ordinary components generated by the canonical vectors. Then
\begin{equation}
\eps_F(s,\pi\times\tau_\eta,\psi_m)
   =\mathcal C\,\mathfrak A,
\label{eq:even-nonmatching-13}
\end{equation}
where
\begin{equation}
\mathfrak A=
 \sum_{Y\in M_2(k)}
 \mathcal L_4\!\left(
     \mathsf D_C(\mathcal Z(Y))U_C(\bar\rho)^{-1}v_4\right)
 \mathcal L_2\!\left(
     \mathsf D_a(Y)\mathsf S_a(\bar B_\Phi)^{-1}v_2\right).
\label{eq:even-nonmatching-14}
\end{equation}
The sum is unnormalized. In particular its cardinality is \(q^4\), before any character cancellation.

 We use the quartic-by-quadratic JPSS functional equation, with self-dual additive measure for \(\psi_m\) and the same quotient measure in both integrals. In the original integral, the right upper roots at depth \(\ell\) give
\(\mathbf r_2g\equiv\mathbf r_2\pmod{T^b}\). Together with quadratic compact support, this first puts \(g\), up to its left upper unipotent, in \(\mathsf K_\ell^{(2)}\). At the middle digit the row condition is \(\mathbf r_2Y=0\).

The quadratic generic coefficient of \(\mathsf D_a(Y)\) vanishes unless \(Y\) belongs to \(k_2+\mathfrak n_2(k)\). Indeed \(k_2+\mathfrak n_2(k)\) is precisely the orthogonal complement of \(\mathfrak n_2(k)\) for its commutator pairing. Its intersection with \(\mathbf r_2Y=0\) is \(\mathfrak n_2(k)\): a field multiplication matrix whose last row is zero is zero. Thus \(g\in N_2\mathsf K_b^{(2)}\). The two ordinary characters cancel, and the original integral is exactly the positive volume
\begin{equation}
C_0=\vol\bigl((N_2\cap \mathsf K_b^{(2)})\backslash \mathsf K_b^{(2)}\bigr).
\label{eq:even-nonmatching-15}
\end{equation}

We use the dual chart \(P_0(g_\vee)n_+(\mathbf c\mathbf r_2)\)
from the proof of Theorem~\ref{thm:odd-nonmatching-quadratic},
with \(g_\vee=w_2g^{-t}\) and \(\mathbf c=-x^t\).
Its column substitution has Jacobian one.
Right lower-left roots at depth \(b\) force
\(\mathbf c\in(T^\ell\OO_F)^2\); the right generic law then removes this column. Its self-dual volume is
\begin{equation}
q^{m+1-2\ell}=q.
\label{eq:even-nonmatching-17}
\end{equation}
The remaining lower-left roots give
\begin{equation}
g_\vee^{-1}e_1\equiv\operatorname{col}(B_\Phi)\pmod{T^\ell}.
\label{eq:even-nonmatching-18}
\end{equation}
Write quadratic compact support as
\(g_\vee=nT^\nu j\), where
\(j\in M_{\OO_K^\times}\mathsf K_\ell^{(2)}\).
Since \(n^{-1}e_1=e_1\) and \(j^{-1}e_1\) is primitive, \eqref{eq:even-nonmatching-18} forces \(\nu=0\). Thus the determinant has absolute value one, directly from a primitive-column condition.

The lower residue digits of \eqref{eq:even-nonmatching-18} select the single field class \(B_\Phi^{-1}\) modulo \(U_K^\ell\). At its last digit the remaining matrices are
\[
 g_\vee=(I+T^\ell Y)M_{B_\Phi^{-1}},\qquad Y\in M_2(k),
\]
modulo the one-dimensional left upper subgroup. Consequently there are \(q^3\) quotient classes, each of volume \(C_0\). Equivalently their contribution is \(q^{-1}\sum_Y\); the factor \(q\) in \eqref{eq:even-nonmatching-17} cancels this \(q^{-1}\). This proves the exact normalization in \eqref{eq:even-nonmatching-14}.

The matrix \(N\) in \eqref{eq:even-nonmatching-11} is upper unipotent, and its simple-root sum is \(a_{g,1}+a_{g,1}=0\). Furthermore
\[
P_0((I+T^\ell Y)M_{B_\Phi^{-1}})
   =N(1+T^\ell\mathcal Z(\widetilde Y))M_\rho^{-1}.
\]
The trace identity before reduction is
\begin{equation}
\tr\!\left(A\,N^{-1}
              \diag(0,\widetilde Y)N\right)
       =\tr(G\widetilde Y).
\label{eq:even-nonmatching-20}
\end{equation}
Indeed \(NA N^{-1}=P_0(M_{B_\Phi^{-1}})A P_0(M_{B_\Phi^{-1}})^{-1}\), whose lower-right block is \(M_{B_\Phi}^{-1}GM_{B_\Phi}=G\). Thus the complete ordinary phases in the two Whittaker coefficients cancel. The factors left from the two field actions are exactly \eqref{eq:even-nonmatching-3}, giving \eqref{eq:even-nonmatching-13}–\eqref{eq:even-nonmatching-14}.

The finite summand is invariant under adding a strictly upper quadratic matrix to \(Y\). One may see this either from the quotient integral or from \eqref{eq:even-nonmatching-9}, \eqref{eq:even-nonmatching-20}, and the two generic fixed-vector laws; the two cocycle phases are equal. Hence one can equivalently sum over lower triangular \(Y\) and multiply by \(q\).

Both automorphic Euler factors are one because the two supercuspidals have unequal ranks. Thus the gamma factor obtained from JPSS is the epsilon factor.
\end{proof}

In the remaining finite calculations, retain the normalized operators,
vectors, and functionals constructed in Lemma~\ref{lem:even-common-jpss}.

Let \(\chi\) be a quasi-character of \(K^\times\) of Swan conductor \(m=2\ell\), with ordinary coefficient \(c_\chi\). Put
\[
 h_\chi(u)=
 \chi(1+T^\ell\widetilde u)^{-1}
 \psi_K(T^\ell c_\chi\widetilde u),\qquad
 G_K(h)=q^{-1}\sum_{u\in k_2}h(u).
\]

\begin{lemma}[Repeated quadratic leading residue]
\label{lem:even-repeated-comparison}
If the leading characteristic polynomial in
Definition~\ref{def:even-common-data} is the square of an irreducible
quadratic, the complete finite Rankin--Selberg coefficient
\(\mathfrak A\) equals
\begin{equation}
\mathfrak W=
 G_K(h_\xi h_\eta)^2\,
 G_K(h_\xi h_\eta^\sigma)^2,
 \qquad
 h_\eta^\sigma(u)=h_\eta(u^\sigma).
\label{eq:even-nonmatching-33}
\end{equation}
This holds for both quartic candidates and every odd \(r_0<2m\)
in the period-two case.
\end{lemma}
\begin{proof}
\noindent\proofstep{1}{Repeated quadratic residue}\hypertarget{proofstep:975425}{} 
For either possible residue polynomial, \(C\) is cyclic, the radical of the commutator form in \eqref{eq:even-nonmatching-9} is
\(\mathcal A=k[C]\), and its dimension is four. An irreducible middle representation with its prescribed radical values has dimension \(q^6\). The image of \(\mathfrak n_4(k)\) is a Lagrangian, and its fixed space is a line.

When \(\bar\Phi=g_c^2\), with \(c\in k_2\setminus k\), the complete radical value for both quartic candidates is
\begin{equation}
\mathsf D_C(\varphi(C))
   =\Psi_K(c\,\varphi(c)^2)\,I,\qquad
 \mathcal A\simeq k[Z]/g_c(Z)^2.
\label{eq:even-nonmatching-21}
\end{equation}
Here \(\Psi_K=\Psi\circ\Tr_{k_2/k}\). The nilpotent part of \(\mathcal A\) is included.

 The commutator pairing is
\(\Psi(\tr([C,Y]Z))\), so its radical is the centralizer of \(C\). Cyclicity identifies this with \(k[C]\). A strictly upper triangular polynomial in \(C\) is zero: it kills the cyclic first vector, and commutation with \(C\) then makes it kill the entire cyclic basis. The upper space has dimension six, and is isotropic because the product of two strictly upper matrices has zero trace against the upper Hessenberg matrix \(C\). The finite Stone–von Neumann calculation therefore gives dimension \(q^6\) and a one-dimensional generic fixed space. This determines the irreducible Heisenberg factor; retain its
multiplicity space in the ordinary representation.

For the unramified quartic candidate let \(z=\varphi(A)\). Its residue belongs to \(k_2\), so \(\Tr_{L/K}z\in T\OO_K\) and \(\overline{N_{L/K}z}=\varphi(c)^2\). The lower label \(\lambda\) is ordinary on \(1+T^\ell\OO_L\), since \(h_0<2\ell\); its ordinary phase cancels the lower part of the subtraction in \eqref{eq:even-nonmatching-8}. In
\begin{equation}
N_{L/K}(1+T^\ell z)
   =1+T^\ell\Tr_{L/K}z+T^{2\ell}N_{L/K}z
\label{eq:even-nonmatching-22}
\end{equation}
the trace term lies in \(U_K^{\ell+1}\). Its \(\xi\)-value cancels the remaining linear trace. The last term is precisely \eqref{eq:even-nonmatching-21}.

For the period-two field \(E/K\), the same trace and norm assertions hold. The \(E\)-depth of \(T^\ell z\) is at least \(m\), which is at least \((r_0+1)/2\). Hence
\(\lambda_0(1+T^\ell z)=
 \psi_K(T^\ell\Tr_{E/K}(\beta_0z))\).
The inverse and product corrections have hereditary grade \(2m-r_0>0\), so they are trivial after the ordinary trace. The trace term in \eqref{eq:even-nonmatching-22}, with \(E/K\) in place of \(L/K\), is again at \(K\)-depth at least \(\ell+1\). It and the complete \(\lambda_0\)-phase cancel the subtraction in \eqref{eq:even-nonmatching-8}. The norm term gives \eqref{eq:even-nonmatching-21}. Only the inequality \(r_0<2m\) is used in these depth estimates; the stronger condition \(r_0<m\) is unnecessary. 

\noindent\proofstep{2}{A parabolic reference}\hypertarget{proofstep:978304}{} 
Let \(\tau_\xi\) be the canonical rank-two representation with parameter \(\Ind_{W_K}^{W_F}\xi\), and choose a generic unitary unramified \(\mu\). The normalized induction
\begin{equation}
\pi_{\mathrm{ref}}=(\tau_\xi\mu)\boxplus(\tau_\xi\mu^{-1})
\label{eq:even-nonmatching-23}
\end{equation}
has an ordinary vector, generic vector, and functional giving exactly \eqref{eq:even-nonmatching-7}, \eqref{eq:even-nonmatching-14}, and \eqref{eq:even-nonmatching-15}, with residue polynomial \(g_c^2\) and radical \eqref{eq:even-nonmatching-21}. On polynomial units use the scalar
\begin{equation}
\Xi_{\mathrm{ref}}(p(A_*))=\xi(p(T^mC_\xi))^2,\qquad
 A_*=\begin{pmatrix}G_\xi&0\\E_{12}&G_\xi\end{pmatrix},
 \quad G_\xi=M_{T^mC_\xi}.
\label{eq:even-nonmatching-24}
\end{equation}
Normalized principal polynomial units act as the identity on the finite component generated by the projected vector.

 We use lower parabolic induction and its open upper chart. Let \(v_\xi\) be the canonical quadratic ordinary and generic vector, and define a section by
\begin{equation}
f_0(n_+(S))=
 1_{T^bM_2(\OO_F)}(S)\,
 \psi_m(S_{21})\,v_\xi\otimes v_\xi.
\label{eq:even-nonmatching-25}
\end{equation}
Here the section is zero outside the indicated subset of the open
chart. To check its ordinary character, write a right multiplier
in \(\mathsf K_b^{(4)}\) in blocks \(D_1,B,L,D_2\), in row order.
For \(S\) in the support the new upper coordinate is
\((D_1+SL)^{-1}(B+SD_2)\), congruent to \(S+B\) modulo \(T^{2b}\).
The diagonal pivots are congruent to \(D_1,D_2\) to that precision.
Applying the same argument to the inverse proves preservation
of the entire support. Since \(2b>m\), the diagonal characters and
the modulation on the upper block give precisely the trace character
of \(A_*\). The pivots have unit determinant in absolute value.

Let \(L_\xi\) be the normalized quadratic Whittaker functional
and \(\psi_N(n)=\psi_m(\sum_{i=1}^3n_{i,i+1})\).
On sections compactly supported modulo the lower parabolic in
this open chart take
\[
 f\longmapsto \int_{M_2(F)}
  (L_\xi\otimes L_\xi)(f(n_+(S)))\,
                 \psi_m(-S_{21})\,dS .
\]
Upper-block translation and the two diagonal upper unipotents
give the required generic character, since the latter preserve
\(S_{21}\) and the measure. This functional extends to the full
induction. Indeed a finite sum of relations
\(\pi_{\rm ref}(n)f-\psi_N(n)f\) is killed by averaging with
inverse generic weight over a compact open subgroup of \(N_4\)
containing the finitely many \(n\). If that sum belongs to the
open-chart subspace, the average leaves its functional value
unchanged. Thus the functional factors through the image of
this subspace in the twisted coinvariants, where one extends it
linearly. Its value at \(f_0\) is the positive volume of
\(T^bM_2(\OO_F)\). Divide by that volume.
Applying the probability projector
\(q^{-6}\sum_{U\in\mathfrak n_4(k)}\mathsf D_C(U)\)
then gives the generic vector with value one. Each term has its prescribed Whittaker character, so this normalization does not require a nonvanishing conjecture. The row decomposition and finite-line sum in \eqref{eq:even-nonmatching-13}--\eqref{eq:even-nonmatching-14} give the original integral \eqref{eq:even-nonmatching-15}.

The neutral monic-polynomial change of basis in the proof of Theorem~\ref{thm:odd-nonmatching-quadratic} transports this section to the nonmatching companion polynomial. It introduces no generic scalar. Modulo \(T\), \(g_c(A_*)\) has lower-left block \(I\),
so the residue is cyclic with polynomial \(g_c^2\). Squaring the quadratic field value gives
\(\xi(1+T^\ell u)^2=\xi(1+T^{2\ell}u^2)\), which is exactly \eqref{eq:even-nonmatching-21}.

Consider a principal polynomial unit. In the original lower-parabolic coordinates it has the form
\[
 u=\begin{pmatrix}a&0\\L&a\end{pmatrix},\qquad
 a\in1+T\OO_K,\qquad R=La^{-1}.
\]
Commutation with \(A_*\) gives the exact identity
\begin{equation}
[G_\xi,R]=aE_{12}a^{-1}-E_{12}.
\label{eq:even-nonmatching-26}
\end{equation}
In the Gaussian factorization of \(n_+(S)u\), the diagonal phase and
the modulation change in \eqref{eq:even-nonmatching-25} are
\[
 \psi_m(\tr(G_\xi[S,R])),\qquad
 \psi_m(\tr(E_{12}(a^{-1}Sa-S))).
\]
Equation \eqref{eq:even-nonmatching-26} cancels these phases. The remaining terms have depth at least \(2b>m\). The two diagonal field values multiply to \(\xi(a)^2\), and the reciprocal unramified labels cancel. Thus the section has the scalar action \eqref{eq:even-nonmatching-24}.

After projection the conclusion is unchanged. Such a unit centralizes the ordinary coefficient and is congruent to one in the companion order; conjugating a middle lift preserves its normalized displacement by exact cancellation of the ordinary trace. It therefore commutes with every \(\mathsf D_C(Y)\), and with the generic projector. This proves the last assertion. For the types, let $u\in1+T\OO_F[A]$.
In period two, Lemma~\ref{lem:integral-period-two-companion-vector}
gives $U_E^1\subset H^1$ with character $\xi_E$ throughout
$0<r_0<2m$, including $D=0$. Thus the compact type vector has
eigenvalue $\xi_E(u)$.
For a repeated unramified quartic coefficient, retain the lower type for $\lambda$ and its twist $\xi\circ N_{L/K}$.

The lower field unit $u$ has residue one. At tame lower depth its
finite cuspidal action is therefore trivial; at odd positive lower
depth its action is the prescribed character. At even lower depth
$h_0=2e$, use the normalized lower Heisenberg operators.
Since $u$ commutes with the lower coefficient $\beta_\lambda$,
\[
 \tr(\beta_\lambda uZu^{-1})
       =\tr(\beta_\lambda Z).
\]
The complete linear trace correction cancels, the residue action
is the identity, and all remaining products have depth at least
$2e+1>h_0$. The prescribed principal-field character is therefore
$\lambda(u)$ on the entire lower factor, with the scalar
twist $\xi(N_{L/K}u)$ retained. Hence the compact quartic type
vector has eigenvalue $\Gamma(u)$, as in
Lemma~\ref{lem:integral-unramified-companion-vector}.

In both cases, $u$ centralizes the coefficient and normalizes
the companion order, so it commutes with the ordinary
projector. Its residue is the identity, and exact trace
cancellation shows that it commutes with every normalized middle
displacement and with the generic projector. Its normalized
action consequently fixes the projected vector and every vector
generated from it by those displacements. It is the identity on
the complete cyclic finite component, including any multiplicity
present in the ambient ordinary space. This proves the asserted
principal polynomial-unit action without an irreducibility
assumption on that ambient space.

\noindent\proofstep{3}{Rank-two scalar factors}\hypertarget{proofstep:983740}{} 
Let \(\chi\) be a quasi-character of \(K^\times\) of Swan conductor \(m=2\ell\), with ordinary coefficient \(c_\chi\), and suppose \(r_0<2m\).
Then the exact rank-two standard factor is
\begin{equation}
\begin{split}
 \eps_K(s,\Pi_0\otimes\chi,\psi_K)
 ={}&
 \lambda_0(\beta_0+c_\chi)^{-1}
 \chi(N_{E/K}(\beta_0+c_\chi))^{-1}
 \psi_K(\Tr_{E/K}\beta_0)\\
 &{}\cdot Q^{2m(1/2-s)}G_K(h_\chi)^2,
 \qquad Q=q^2.
 \end{split}
\label{eq:even-nonmatching-27}
\end{equation}

 We use the same hereditary Godement–Jacquet Fourier test as in the odd scalar calculation: it is supported on \(1+\frP^{m+1}\), with inverse ordinary character of \(\beta_0+c_\chi\). The Fourier support is
\((\beta_0+c_\chi)(1+\frP^m)\), because \(2m>r_0\). The minimal ordinary character cancels; its inverse correction has hereditary grade \(2m-r_0>0\). The constant field and trace factors are exactly those in \eqref{eq:even-nonmatching-27}.

At even \(m\), representatives of \(\frP^m/\frP^{m+1}\) are \(T^\ell\diag(u,v)\), \(u,v\in k_2\). Their determinant expansion leaves
\[
Q^{-1}\sum_{u,v\in k_2}
 h_\chi(u+v)\Psi_K(\overline{T^mc_\chi}\,uv)
 =
 Q^{-1}\sum_{u,v}h_\chi(u)h_\chi(v)
 =G_K(h_\chi)^2.
\]
This is the complete quadratic-refinement identity, including the diagonal values. Here \(\vol(M_2(\OO_K))=Q^2\), and \(\frP\) has index
\(Q^3\) in that lattice. Thus
\(\vol(\frP^{m+1})=\vol(T^\ell\frP)=Q^{-2m-1}\).
Each middle coset has the same multiplicative volume as the
original group, and \(|\det(\beta_0+c_\chi)|_K=Q^{2m}\).
Before the middle sum the full multiplier is therefore
\[
 Q^{-2m-1}Q^{2m(3/2-s)}
       =Q^{-1}Q^{2m(1/2-s)} ,
\]
which accounts for the normalization \(Q^{-1}\) above. No strict-stability estimate is used. Rank-two local Langlands identifies this computed standard factor with that of \(\rec_{2,K}(\Pi_0)\otimes\chi\). 

\noindent\proofstep{4}{Polynomial-unit operators}\hypertarget{proofstep:985498}{} 
The finite components in the two repeated-quadratic types and in the parabolic reference have the same normalized operators \(U_C(u)\), for every \(u\in\mathcal A^\times\). The statement includes the square-zero units of \(\mathcal A=k[Z]/g_c^2\).

The radical calculation \eqref{eq:even-nonmatching-21} together with \eqref{eq:even-nonmatching-23}--\eqref{eq:even-nonmatching-26} identifies the entire radical and hence the irreducible Heisenberg factor. We fix the remaining operator scalars by the standard functional equation.

Write
\[
 h_\xi(x)=\xi(1+T^\ell\widetilde x)^{-1}
             \psi_K(T^\ell C_\xi\widetilde x).
\]
For \(t\in k\), choose a scalar quasi-character \(\chi_t\) of \(F^\times\) with ordinary coefficient \(T^{-m}t\), allowing smaller Swan conductor when \(t=0\), and put
\[
j_t(u)=\chi_t(1+T^\ell\widetilde u)^{-1}
                   \psi_F(T^{-\ell}t\widetilde u),
\qquad
 H_t(x)=h_\xi(x)\,
 j_t(\Tr_{k_2/k}x)\,
 \Psi(tN_{k_2/k}x).
\]
Every \(c+t\) is nonzero. Let \(e_2(Y)\) denote the second elementary coefficient of \(Y\). Applying the maximal-order even GJ equation, with arbitrary vectors and functionals in the ordinary space, gives the exact operator identity
\begin{equation}
U_C(C+tI)=
 G_K(H_t)^{-2}q^{-8}
 \sum_{Y\in M_4(k)}
 j_t(\tr Y)\,
 \Psi(t e_2(Y))\,\mathsf D_C(Y)^{-1}.
\label{eq:even-nonmatching-30}
\end{equation}
Here and below \(U_C(C+tI)\) means the unit operator for \(A+tI\), after division by its field value.

To verify every scalar in \eqref{eq:even-nonmatching-30}, twist the given representation by \(\chi_t\circ\det\) and use ordinary coefficient \(T^{-m}(A+tI)\). Expansion of \(\det(1+T^\ell Y)\) shows that its normalized middle operator is
\[
j_t(\tr Y)^{-1}
       \Psi(t e_2(Y))\mathsf D_C(Y).
\]
Write \(B_t=T^{-m}(A+tI)\), using \(A_*\) for the reference
in its initial coordinates. Since \(c+t\ne0\), the Fourier
volume after the determinant power in
\eqref{eq:maximal-order-even-gj} leaves \(q^{-8}\) at the centre.
On extracting \(U_C(C+tI)^{-1}\) on the right, the scalar common
to the two sides for each representation is
\[
 q^{-4m(s-1/2)}
 \frac{\omega_\pi(T)^m\,\psi_F(\tr B_t)}
      {\Xi_\pi(A+tI)\,\chi_t(\det B_t)} .
\]
Indeed the scalar matrix \(T^{-m}\) acts before the unit,
and the twist is evaluated on the full determinant.
For the reference use \(\Xi_{\rm ref}\).

To see the same scalar on the character side, put
\(\xi_t=\xi(\chi_t\circ N_{K/F})\) and \(d_t=C_\xi+T^{-m}t\).
The normalized middle function for \(\xi_t\) at \(d_t\) is
\(H_t\), by expanding the norm through \(T^{2\ell}\).
For \(L/K\) its counterpart at \(B_t\) is
\[
 y\longmapsto H_t(\Tr_{k_4/k_2}y)
           \Psi_K\bigl((c+t)N_{k_4/k_2}y\bigr).
\]
In fact the lower label is ordinary at \(\ell\), even for
\(h_0=2\ell-1\), so its phase cancels the lower linear trace.
An integral auxiliary addition at tame depth contributes
trivially to this middle function. The constant term of the
Tate sum retains the full inverse label at \(B_t\) and its
additive trace, as in the displayed scalar.

For the unramified quartic, the already proved standard character comparison \ref{prop:unramified-quartic-character-comparison} evaluates the remaining number as \(G_K(H_t)^2\). More explicitly, the norm-pullback middle sum over \(k_4/k_2\) is \(-G_K(H_t)^2\), by the norm Gauss identity, and the unramified degree-four induction constant is \(-1\). The two signs cancel. Since \(m\) is even, the type's unramified rectifier at \(T^{-m}\) is one.

For period two apply Proposition~\ref{prop:period-two-gj-descent}
and \eqref{eq:even-nonmatching-27} with \(\chi=\xi_t\).
Here \(B_t=\beta_0+d_t\), so
\(\lambda_0(B_t)\xi_t(N_{E/K}B_t)=
 \Xi_\pi(B_t)\chi_t(\det B_t)\).
The additive trace of \(d_t\) over the quadratic type field
is zero. This leaves \(G_K(H_t)^2\) throughout \(r_0<2m\). For the reference, GJ multiplicativity gives the square of the quadratic standard factor; its two signs and reciprocal unramified labels cancel, again leaving \(G_K(H_t)^2\). Removing the common field, additive, and determinant factors in the GJ equation gives
\[
 q^{-8}\left[\sum_Yj_t(\tr Y)
       \Psi(t e_2(Y))\mathsf D_C(Y)^{-1}\right]
       U_C(C+tI)^{-1}=G_K(H_t)^2I.
\]
This proves \eqref{eq:even-nonmatching-30}, with no unspecified intertwining scalar.

It remains to prove that the indicated linear units generate the whole residue unit group. For any monic quartic \(f\) with no root in \(k\), consider the subgroup of \((k[Z]/f)^\times/k^\times\) generated by the classes of \(Z+t\), \(t\in k\). It contains all reduced fractions \(M(Z)/D(Z)\) in which \(M,D\) are split monic, \(\deg M\le2\), \(\deg D\le1\). Two such fractions equal modulo \(f\), up to a scalar, have cross-products of degree at most three. They therefore give an equality of polynomials. Monicity forces the scalar to be one, and coprimality then recovers both \(M\) and \(D\).

For \(D=1\) there are \(1+q+q(q+1)/2\) choices. For each of the \(q\) linear denominators, the numerator has no root equal to its root, giving \(1+(q-1)+q(q-1)/2\) choices. Thus the subgroup has at least
\begin{equation}
N_f=1+q+\frac{q(q+1)}2+
       q\left(1+(q-1)+\frac{q(q-1)}2\right)
\label{eq:even-nonmatching-32}
\end{equation}
elements. Twice this is \(q^3+2q^2+3q+2\), strictly greater than
\((q^4-1)/(q-1)=q^3+q^2+q+1\), an upper bound for the whole projective unit group. A proper subgroup has index at least two. Hence the linear units and scalar units generate all of \((k[Z]/f)^\times\). The inequality remains strict for \(q=2\) and \(f=g_c^2\).

Normalized scalar units act trivially, and the principal-unit calculation following \eqref{eq:even-nonmatching-26} proves that principal polynomial units act trivially on the finite component. Thus \eqref{eq:even-nonmatching-30} identifies every residue unit operator, including \(U_C(\bar\rho)\). If the ordinary space has a multiplicity space, the right side of \eqref{eq:even-nonmatching-30} acts as the identity on it. Consequently every generated unit does also. Both the generic vector and the generic functional are fixed by the normalized upper displacements. Their respective fixed spaces in the Heisenberg factor are one-dimensional, and their pairing equals one. The multiplicity pairing is therefore removed without assuming that the ordinary space is irreducible. 

\noindent\proofstep{5}{The repeated quadratic comparison}\hypertarget{proofstep:990725}{} 
For both quartic candidates with \(\bar\Phi=g_c^2\), the finite number on the Weil side is \(\mathfrak W\) from \eqref{eq:even-nonmatching-33}.

 By the unit-operator identification \eqref{eq:even-nonmatching-30}--\eqref{eq:even-nonmatching-32} the complete finite sum \eqref{eq:even-nonmatching-14} is identical for the quartic supercuspidal and the parabolic reference. This assertion includes the entire middle quotient, the radical, the generic line, the nilpotent residue-unit action, and all probability normalizations.

For the reference, Rankin–Selberg multiplicativity evaluates the factor as the product for its two inducing rank-two representations. Proposition~\ref{prop:common-quadratic-pair}, applied to the Weil characters of the two inducing types, gives
\[
\eps_F(s,\tau_\xi\times\tau_\eta,\psi_F)
 =
 \eps_K(s,\xi\eta,\psi_K)
 \eps_K(s,\xi\eta^\sigma,\psi_K).
\]
The reciprocal unramified \(\mu\)-factors cancel. Dividing the squared product by its field values leaves exactly \eqref{eq:even-nonmatching-33}. For this parabolic reference, triviality of its pair Euler factors follows from the disjoint leading orbits of its inducing rank-two representations and the test, rather than from an assertion that the reference is supercuspidal. Disjointness in \eqref{eq:even-nonmatching-1} also ensures that all four rank-one factors have the stated top Swan conductor and trivial Euler factor.

Compute the Weil factor independently. In the unramified quartic case Mackey decomposition gives the two labels
\(\Gamma(\eta\circ N_{L/K})\) and
\(\Gamma(\eta^\sigma\circ N_{L/K})\).
The lower \(\lambda\)-part is ordinary at depth \(\ell\); after its trace subtraction each of their middle sums is the norm-pullback sum for \(h_\xi h_\eta\) or \(h_\xi h_\eta^\sigma\). Each norm-pullback sign is minus, and their product is plus. The two induction constants also have product one. Thus their finite product is \eqref{eq:even-nonmatching-33}.

In the period-two case Mackey gives the two inductions from \(K\) of
\[
 \rec_{2,K}(\Pi_0)\otimes\xi\eta,\qquad
 \rec_{2,K}(\Pi_0)\otimes\xi\eta^\sigma.
\]
We apply the rank-two scalar formula \eqref{eq:even-nonmatching-27}. It gives exactly \eqref{eq:even-nonmatching-33}, even when \(r_0\ge m\); the two minimal trace phases cancel. In both cases Lemma~\ref{lem:even-field-normalization} identifies
the remaining full field values with \(\mathcal C\) at \(\psi_m\).
Hence \(\mathfrak A=\mathfrak W\).
\end{proof}

For the degree-four case \(\bar A=c\in k_4\) has degree four over \(k\), and \(a=\bar X\in k_2\setminus k\). For coefficient-field lifts put
\begin{equation}
h_c(x)=\Gamma(1+T^\ell\widetilde x)^{-1}
                 \psi_L(T^\ell H\widetilde x),\qquad
 h_a(u)=\eta(1+T^\ell\widetilde u)^{-1}
                 \psi_K(T^{-\ell}X\widetilde u).
\label{eq:even-nonmatching-35}
\end{equation}
Write \(\Tr\) and \(N\) for trace and norm from \(k_4\) to \(k_2\) in the next formula.

\begin{lemma}[Degree-four leading residue]
\label{lem:even-degree-four-comparison}
For the data of Definition~\ref{def:even-common-data} with an
irreducible leading characteristic polynomial of degree four,
the complete finite Rankin--Selberg coefficient \(\mathfrak A\)
equals
\begin{equation}
\begin{split}
 \mathfrak W(h_c,h_a)=q^{-4}\sum_{x,y\in k_4}
 &h_c(x)h_c(y)\,
 h_a(\Tr x)\,
 h_a((\Tr y)^\sigma)\\
 &{}\cdot
 \Psi_K(aN x+a^\sigma N y).
 \end{split}
\label{eq:even-nonmatching-37}
\end{equation}
The equality holds with every quadratic refinement.
\end{lemma}
\begin{proof}
\noindent\proofstep{1}{Degree-four residue refinements}\hypertarget{proofstep:994342}{} 
For example
\begin{equation}
h_c(x+y)=h_c(x)h_c(y)\Psi_{k_4}(cxy),\qquad
 h_c(x)^2=\Psi_{k_4}(cx^2),
\label{eq:even-nonmatching-36}
\end{equation}
and define $h_a$ by the identical quotient with the rank-two field character and ordinary coefficient $a$. The radical action is
\(\mathsf D_C(M_x)=h_c(x)^{-1}\); in rank two it is \(h_a(u)^{-1}\).
The right side of \eqref{eq:even-nonmatching-37} is the product of the two complete Tate middle sums, and has modulus one. The two induction signs have product one.

\noindent\proofstep{2}{Changing the ordinary coefficients}\hypertarget{proofstep:994902}{} 
For fixed \(c,a\) and \(\Psi\), there is a constant \(\Delta_{\mathrm{cmp}}\) of modulus one such that
\begin{equation}
\mathfrak A(h_c,h_a)
       =\Delta_{\mathrm{cmp}}\mathfrak W(h_c,h_a)
\label{eq:even-nonmatching-38}
\end{equation}
for every pair of refinements satisfying \eqref{eq:even-nonmatching-36} and its quadratic analogue. No value of \(\Delta_{\mathrm{cmp}}\) is assumed in this assertion.

 Keep the characters \(\Gamma,\eta\) fixed. Changing the ordinary coefficients by
\begin{equation}
H\longmapsto H+T^{-\ell}u,\qquad
 T^{-m}X\longmapsto T^{-m}X+T^{-\ell}v,
 \quad u\in\OO_L,\ v\in\OO_K
\label{eq:even-nonmatching-39}
\end{equation}
does not change their characters on \(U^{\ell+1}\). It preserves the leading residues, cyclicity, and the coprimality condition. Formula \eqref{eq:even-nonmatching-35} changes by the arbitrary additive characters
\(\Psi_{k_4}(\bar u\,x)\) and \(\Psi_K(\bar v\,u')\), respectively. Nondegeneracy of the two trace pairings shows that all refinements are realized.

For each choice, the finite Rankin--Selberg calculation \eqref{eq:even-nonmatching-13}--\eqref{eq:even-nonmatching-14} computes the same Rankin–Selberg factor as the product of its new field scalar \eqref{eq:even-nonmatching-3} and its finite sum. Independently, the two rank-one Tate calculations compute the same Weil factor with exactly that same field scalar and the finite number \eqref{eq:even-nonmatching-37}. Lemma~\ref{lem:even-field-normalization} identifies the two
field scalars for every such choice of ordinary coefficients. Thus their quotient is independent of the choices \eqref{eq:even-nonmatching-39}.

The normalized finite actions are identified intrinsically: \eqref{eq:even-nonmatching-8}, its complete radical, the generic line, and the determinant-one action of the odd field-residue torus specify them. A change of field lift is a principal polynomial unit; its scalar is removed exactly as in the principal-unit calculation following \eqref{eq:even-nonmatching-26}. Hence \eqref{eq:even-nonmatching-38} holds for every finite refinement.

One may make \(\Gamma,\eta\) unitary by independent unramified twists. Neither the finite refinements nor the normalized unit operators change. At \(s=1/2\), the two local functional equations have unit-modulus epsilon constants for unitary data and self-dual measures. Since the factors in \eqref{eq:even-nonmatching-3} are values at units, they also have modulus one. Therefore \(|\Delta_{\mathrm{cmp}}|=1\). This uses only unitarity of the two functional equations, and neither a conductor comparison nor the desired factor identity. 

\noindent\proofstep{3}{The arithmetic Fourier coefficient}\hypertarget{proofstep:997575}{} 
For the following finite calculation one may assume
\begin{equation}
a+a^\sigma=1,\qquad
 \Psi(x)=(-1)^{\Tr_{k/\mathbb F_2}x}.
\label{eq:even-nonmatching-40}
\end{equation}
Put
\[
\begin{gathered}
 g(Z)=Z^2+Z+d_a,\qquad d_a=a^2+a,\qquad z=c+a,\\
 \delta_f=z+z^{q^2},\qquad n_z=z^{1+q^2},
 \qquad t_f=\delta_f+\delta_f^q=\Tr_{k_4/k}c,\\
 B_f=\begin{cases}0,&t_f=0,\\t_f^{-1/2},&t_f\ne0,\end{cases}
 \qquad
 v_B=B_f\delta_f+\sqrt{\delta_f+1}\in k,\qquad
 h_{\mathrm{AS}}=n_z/\delta_f^2.
 \end{gathered}
\]
For a function \(\mathcal F\) of the two refinements, define its Fourier coefficient by
\[
\widehat{\mathcal F}(B_f,0)=
 q^{-6}
 \sum_{\gamma_4\in\widehat{k_4},\,\gamma_2\in\widehat{k_2}}
 \gamma_4(B_f)\,
 \mathcal F(h_c\gamma_4,h_a\gamma_2),
\]
where the hats denote additive character groups. Then
\begin{equation}
\widehat{\mathfrak W}(B_f,0)
   =q^{-2}h_c(B_f)\Psi(B_f^2)\,
       \Psi_K\!\left(v_B^2(\delta_f+1)h_{\mathrm{AS}}\right).
\label{eq:even-nonmatching-43}
\end{equation}
In particular this Fourier coefficient has modulus \(q^{-2}\) and is nonzero.

 We first justify \eqref{eq:even-nonmatching-40}, including a general residue character. Put \(p_a=a+a^\sigma\). Dividing \(c,a\) by \(p_a\) and replacing \(\Psi\) by \(x\mapsto\Psi(p_ax)\) leaves all trace pairings unchanged. The two polynomial units \(\rho\) and \(B_\Phi\) are multiplied by scalar units, whose normalized operators are the identity. The companion matrices are conjugated by the corresponding diagonal power-basis change, which preserves the upper flag. The finite sum \eqref{eq:even-nonmatching-14} is therefore transported bijectively.

Now write the new character as \((-1)^{\Tr_{k/\mathbb F_2}(\alpha x)}\). Choose \(s_0\in k^\times\) with \(\alpha s_0^2=1\), replace every displacement \(Y\) by \(s_0Y\), and replace the refinements by \(h_c(s_0x),h_a(s_0u)\). This changes their cocycles to the absolute-trace cocycles without changing the torus actions or the upper fixed lines. Under \(x,y\mapsto s_0x,s_0y\), both cocycles in \eqref{eq:even-nonmatching-37} become the absolute-trace cocycle and the torus actions are unchanged. Hence the finite equality is unchanged, and \eqref{eq:even-nonmatching-40} is legitimate.

Under refinement averaging in \eqref{eq:even-nonmatching-37}, orthogonality gives
\(y=x+B_f\) and
\(\Tr_{k_4/k_2}x\in k\).
Put \(\theta=z/\delta_f\). Then
\(\theta^2+\theta=h_{\mathrm{AS}}\), and write
\[
 x=p_{\mathrm{sum}}+u\theta,\qquad
 p_{\mathrm{sum}}\in k_2,\quad u\in k.
\]
The two equations in \eqref{eq:even-nonmatching-36}, followed by the two norm expansions, leave \(h_c(B_f)\) times the additive character of
\begin{equation}
\begin{split}
 &(\delta_f+1)p_{\mathrm{sum}}^2+
      (u+B_f\delta_f)p_{\mathrm{sum}}\\
 &\qquad
 +u^2\{\delta_f+(\delta_f+1)h_{\mathrm{AS}}\}
 +B_fu(\delta_f+1)+a^\sigma B_f^2
 \end{split}
\label{eq:even-nonmatching-44}
\end{equation}
under \(\Psi_K\). Summation over \(p_{\mathrm{sum}}\) selects \(u=v_B\) and contributes \(q^2\). This value belongs to \(k\): for \(t_f\ne0\),
\[
v_B^2=1+\frac{N_{k_2/k}\delta_f}{t_f},
\]
and the case \(t_f=0\) is immediate. The absolute trace of
\((v_B^2+B_fv_B)\delta_f\) is zero. Indeed its trace to \(k\) is
\((v_B^2+B_fv_B)t_f\), which is zero if \(t_f=0\) and is \(w^2+w\), \(w=v_B/B_f\), otherwise. Also \(B_fv_B\in k\) has zero trace from \(k_2\), and the trace of \(a^\sigma B_f^2\) is \(B_f^2\). These identities reduce \eqref{eq:even-nonmatching-44} exactly to \eqref{eq:even-nonmatching-43}. 

\noindent\proofstep{4}{The finite torus action}\hypertarget{proofstep:1001181}{} 
Let \(\mathsf S_C(w)\) be the normalized field-residue action in rank four. If \(w\in k_4^\times\) is non-scalar, put
\(\mathcal H_w=\operatorname{im}(\Ad M_w-I)\).
Then
\begin{equation}
\mathsf S_C(w)=
 \frac{\tau_w}{q^6}
 \sum_{Z\in\mathcal H_w}
   \Psi(\tr(C ZY_Z))\mathsf D_C(Z),
 \qquad
 (\Ad M_w-I)Y_Z=Z,
\label{eq:even-nonmatching-46}
\end{equation}
where
\begin{equation}
\tau_w=\begin{cases}-1,&[k(w):k]=4,\\q^2,&[k(w):k]=2.\end{cases}
\label{eq:even-nonmatching-47}
\end{equation}
In rank two the corresponding formula has dimension \(q\) and trace \(-1\) at a non-scalar field unit. Scalar units have normalized action \(I\).

For a normalized upper-fixed vector the matrix coefficient is
\begin{equation}
\langle v_4,\mathsf D_C(M_r+U)v_4\rangle
    =h_c(r)^{-1}\Psi(\tr(CM_rU)),
 \quad r\in k_4,\ U\in\mathfrak n_4(k),
\label{eq:even-nonmatching-48}
\end{equation}
and it is zero off \(M_{k_4}+\mathfrak n_4(k)\).

 The finite type has exact covariance
\(\mathsf S_C(w)\mathsf D_C(Y)\mathsf S_C(w)^{-1}
  =\mathsf D_C(\Ad M_wY)\);
the complete ordinary trace cancels under field conjugation. Its action on the odd residue torus is the prescribed determinant-one implementation.

That normalization fixes the signs of the traces in \eqref{eq:even-nonmatching-47}. Decompose
\[
 \End_k(k_4)/k_4
   =(k_4\varphi\oplus k_4\varphi^3)\oplus k_4\varphi^2,
 \qquad \varphi(x)=x^q.
\]
The first summand is hyperbolic and its normalized action is the permutation action on functions on \(k_4\). A non-scalar field unit has trace one on this factor. On the second summand the action is the determinant-one quadratic Weil representation over \(k_2\). It has trace \(-1\) when \(w\notin k_2\), and trace \(q^2\) when \(w\in k_2\). The determinant-one norm-one torus calculation in the proof of Proposition~\ref{prop:period-two-gj-descent} gives the trace $-1$: its restriction contains every character except the trivial character, so its trace at a nonidentity element is \(-1\). Applying the norm-one torus calculation of Proposition~\ref{prop:period-two-gj-descent} to the quadratic extension \(k_2/k\) gives the rank-two trace. Thus \eqref{eq:even-nonmatching-47} follows with its sign.

Let \(d_{\mathcal H}=q^6\) and let \(V\) be the twelve-dimensional symplectic quotient. Schur averaging gives
\[
 \sum_{Y\in V}
 \mathsf D_C(\Ad M_wY)\mathsf D_C(Y)^{-1}
   =d_{\mathcal H}\,\overline{\tau_w}\,\mathsf S_C(w).
\]
The summand for \(Y\) equals
\(\Psi(\tr(C ZY))\mathsf D_C(Z)\), with
\(Z=(\Ad M_w-I)Y\).
Each fiber on \(V\) has cardinality \(|\tau_w|^2\). Dividing gives \eqref{eq:even-nonmatching-46}. The phase is independent of the choice of \(Y_Z\), because \(\mathcal H_w\) is orthogonal to the fixed space. This proves its exact scalar.

Finally average the upper-fixed line over \(\mathfrak n_4(k)\). Orthogonality gives the support in \eqref{eq:even-nonmatching-48}, and \eqref{eq:even-nonmatching-9}, together with the radical value \(h_c(r)^{-1}\), gives its phase. This also proves the rank-two version. 

\noindent\proofstep{5}{Equality of the finite and arithmetic signs}\hypertarget{proofstep:1004365}{} 
For every degree-four residue \(c\), every quadratic residue \(a\), and every pair of refinements,
\begin{equation}
\mathfrak A(h_c,h_a)=\mathfrak W(h_c,h_a).
\label{eq:even-nonmatching-49}
\end{equation}

 The Fourier coefficient equals the arithmetic coefficient \eqref{eq:even-nonmatching-43}. Write \(\rho_f=g(c)\) and \(B_{\Phi,f}=\Phi(a)\) for the residual polynomial units. We use \eqref{eq:even-nonmatching-46} for the inverse torus operators in \eqref{eq:even-nonmatching-14}. By \eqref{eq:even-nonmatching-48}, refinement averaging at frequency \((B_f,0)\) imposes
\begin{equation}
\begin{split}
 Z_4&=\mathcal Z(Y)+B_fI+U_4
          \in\mathcal H_{\rho_f^{-1}},\\
 Z_2&=Y+U_2
          \in\mathcal H_{B_{\Phi,f}^{-1}},
 \qquad U_4\in\mathfrak n_4(k),\quad U_2\in\mathfrak n_2(k).
 \end{split}
\label{eq:even-nonmatching-50}
\end{equation}
When a torus element is scalar, its expansion consists just of \(Z=0\). Put
\(\mathcal B_C(Y,Z)=\tr(CYZ)\).
For a solution of \eqref{eq:even-nonmatching-50}, the exact quartic phase, apart from \(h_c(B_f)^{-1}\), is
\begin{equation}
\mathcal B_C(Z_4,Y_4)
 +\mathcal B_C(\mathcal Z(Y),Z_4)
 +\mathcal B_C(B_fI,U_4),
 \quad
 (\Ad M_{\rho_f}^{-1}-I)Y_4=Z_4.
\label{eq:even-nonmatching-51}
\end{equation}
The quadratic phase is
\begin{equation}
\mathcal B_a(Z_2,Y_2)+\mathcal B_a(Y,Z_2),
 \quad
 (\Ad M_{B_{\Phi,f}}^{-1}-I)Y_2=Z_2.
\label{eq:even-nonmatching-52}
\end{equation}
These formulas follow by multiplying the two displacement operators before applying \eqref{eq:even-nonmatching-48}; they include the affine phase from the generic line. We sum over lower triangular \(Y\) and multiply by \(q\), as permitted by the finite Rankin--Selberg calculation \eqref{eq:even-nonmatching-13}--\eqref{eq:even-nonmatching-14}.

First suppose \(B_{\Phi,f}\in k\). The quadratic normalized action is \(I\); \eqref{eq:even-nonmatching-50} then forces \(Y=0\) and \(U_2=0\). If \(\delta_f=1\), then \(\rho_f\in k_2\setminus k\), \(B_f=0\), and the quartic moving space is the space of maps semilinear for the nontrivial automorphism of \(k_2/k\). Its intersection with \(\mathfrak n_4(k)\) consists of exactly \(q\) maps: they kill \(k_2\), send \(c\) to an arbitrary element of \(k\), and send \(c\rho_f\) to \(\rho_f^q\) times that element. They square to zero. Their preimages under \(\Ad M_{\rho_f}^{-1}-I\) may be chosen as \(k_2\)-multiples of the same maps, so the phase in \eqref{eq:even-nonmatching-51} is zero. The exact factor is
\[
q\cdot\frac{q^2}{q^6}\cdot q=q^{-2}.
\]
This agrees with \eqref{eq:even-nonmatching-43}, because \(v_B=0\).

If \(B_{\Phi,f}\in k\) but \(\delta_f\ne1\), put \(\omega_f=\delta_f+1\). The scalar condition is
\begin{equation}
n_z=s_f\omega_f,\qquad s_f\in k.
\label{eq:even-nonmatching-54}
\end{equation}
Indeed \(\Phi(a)=N_{k_2/k}(n_z)+n_z\omega_f^q\).
Here \(t_f\ne0\): otherwise \(\delta_f,n_z\in k\), and the quadratic equation of \(z\) would imply \(c\in k_2\). Also \(\rho_f\) has degree four, since
\(\Tr_{k_4/k_2}\rho_f=\delta_f(\delta_f+1)\ne0\).

There are \(q^3\) solutions for \(U_4\). To see the count, the moving space is the trace-orthogonal complement of the field algebra; the map from strictly upper matrices to the dual of that algebra has rank three. Its annihilator consists exactly of scalar field multipliers, since an upper triangular field multiplier preserves \(k\cdot1\). The scalar trace equation is automatically zero, leaving three free coordinates.

An explicit affine origin is
\begin{equation}
Y_*=B_f\diag(0,I_2),\qquad
 Z_*=(\Ad M_{\rho_f}^{-1}-I)Y_*
       =B_f\begin{pmatrix}I&J\\0&I\end{pmatrix}.
\label{eq:even-nonmatching-55}
\end{equation}
Its \(U_4=Z_*+B_fI\) is strictly upper. Substitution in \eqref{eq:even-nonmatching-51} gives the constant \(B_f^2(t_f+1)\). The prefactor is \(-q^{-5}\). The refinement identity \eqref{eq:even-nonmatching-38} and the arithmetic calculation \eqref{eq:even-nonmatching-43} give modulus \(q^{-2}\); hence its \(q^3\) unit phases attain their maximum possible absolute sum, and they all equal the phase at \eqref{eq:even-nonmatching-55}. Consequently
\[
\widehat{\mathfrak A}(B_f,0)
   =-q^{-2}h_c(B_f)^{-1}\Psi(B_f^2(t_f+1))
   =-q^{-2}h_c(B_f)\Psi(B_f^2).
\]
For the second equality use \(h_c(B_f)^2=\Psi(t_fB_f^2)\).

This is precisely \eqref{eq:even-nonmatching-43}. In fact the identity
\begin{equation}
\frac{v_B^2\omega_f+1}{\delta_f^2}
       =\frac{\omega_f^q}{t_f}
\label{eq:even-nonmatching-57}
\end{equation}
and \eqref{eq:even-nonmatching-54} show that
\(v_B^2\omega_fh_{\mathrm{AS}}-h_{\mathrm{AS}}\in k\).
The absolute trace from \(k_2\) of \(v_B^2\omega_fh_{\mathrm{AS}}-h_{\mathrm{AS}}\) is zero, whereas \(h_{\mathrm{AS}}\) has absolute trace one, because it defines \(k_4/k_2\). Thus the last sign in \eqref{eq:even-nonmatching-43} is minus.

It remains to consider \(B_{\Phi,f}\notin k\). Divide
\[
\Phi(Z)=g(Z)^2+(t_fZ+p_\Phi)g(Z)+(e_\Phi Z+b_\Phi),
 \qquad e_\Phi\ne0.
\]
The quartic unit \(\rho_f\) now has degree four. In the basis \((1,c,\rho_f,c\rho_f)\) the required matrices are
\begin{equation}
\begin{gathered}
 G=\begin{pmatrix}0&d_a\\1&1\end{pmatrix},\qquad
 M_{\rho_f}=\begin{pmatrix}0&S_f\\I&J_f\end{pmatrix},\\
 C=\begin{pmatrix}G&S_fE_{12}\\E_{12}&G_1\end{pmatrix},
 \qquad G_1=G+J_fE_{12},\\
 S_f=
 \begin{pmatrix}
 b_\Phi&d_ae_\Phi+t_fb_\Phi\\
 e_\Phi&b_\Phi+(1+t_f)e_\Phi
 \end{pmatrix},\qquad
 J_f=
 \begin{pmatrix}
 p_\Phi&e_\Phi+d_at_f+t_fp_\Phi\\
 t_f&p_\Phi+t_f+t_f^2
 \end{pmatrix}.
 \end{gathered}
\label{eq:even-nonmatching-59}
\end{equation}
Put
\[
H_f=I+(1+t_f)E_{12},\qquad
 \Delta_f=e_\Phi^2+t_fp_\Phi e_\Phi+t_f^2b_\Phi,\qquad
 \gamma_f=e_\Phi/\Delta_f.
\]
Multiplication gives \(S_fJ_f+J_fS_f=\Delta_fH_f\).
Moreover \(\Delta_f\ne0\). If \(t_f=0\) this follows from \(e_\Phi\ne0\). Otherwise \(\Delta_f=0\) would make \(Z+e_\Phi/t_f\) divide \(Z^2+p_\Phi Z+b_\Phi\). The relation
\[
 c=\frac{\rho_f^2+p_\Phi\rho_f+b_\Phi}{t_f\rho_f+e_\Phi}
\]
would then make \(c\) affine linear in \(\rho_f=c^2+c+d_a\), contradicting its degree four.

The affine space \eqref{eq:even-nonmatching-50} has dimension five. Indeed lower triangular \(Y\) has three coordinates, and the scalar trace equation imposes \(\tr Y=0\), leaving two. For every such \(Y\), the quartic upper variable solves three independent field-orthogonality equations and has three free coordinates, by the annihilator argument following \eqref{eq:even-nonmatching-54}. The remaining quadratic field-orthogonality equation determines the one upper coordinate \(U_2\) uniquely, since \(E_{12}\) has nonzero pairing with a non-scalar quadratic field multiplier. Thus the count is \(q^5\). The two torus traces are both minus, so its normalized prefactor is
\begin{equation}
q\cdot(-q^{-6})(-q^{-1})=q^{-6}.
\label{eq:even-nonmatching-61}
\end{equation}

On this affine space, after removing \(h_c(B_f)^{-1}\), \eqref{eq:even-nonmatching-51}–\eqref{eq:even-nonmatching-52} are the additive character of a quadratic polynomial. The refinement identity \eqref{eq:even-nonmatching-38} and coefficient \eqref{eq:even-nonmatching-43} give absolute value \(q^{-2}\) for the coefficient, hence absolute value \(q^4\) for its unnormalized sum. Quadratic-sum differencing shows that the polar form has rank two, and that the residual additive character on its three-dimensional radical is trivial. This determines its rank and radical but not its sign.  The sign is fixed by the following explicit nondegenerate plane.

Put
\[
 X_1=E_{14},\qquad X_2=X_1C,\qquad Z_i=[C,X_i],
\]
\begin{equation}
Z_1=\begin{pmatrix}0&H_f\\0&0\end{pmatrix},\qquad
 Z_2=Z_1C,\qquad
 Y_1=\Delta_f^{-1}\diag(S_f,S_f),\qquad
 Y_2=Y_1C.
\label{eq:even-nonmatching-62}
\end{equation}
Both \(Z_i\) are strictly upper triangular, and
\((\Ad M_{\rho_f}^{-1}-I)Y_i=Z_i\).
They are therefore homogeneous changes of \(U_4\) in \eqref{eq:even-nonmatching-50}, leaving \(Y=0\) and \(U_2=0\).
The homogeneous quadratic phase on \(xZ_1+yZ_2\) is
\begin{equation}
\gamma_fx^2+\gamma_fxy+
 \gamma_f(d_a+p_\Phi+t_fb_\Phi/e_\Phi)y^2.
\label{eq:even-nonmatching-63}
\end{equation}
The first numerator is
\(\tr(E_{12}H_fS_f)=e_\Phi\).
For the mixed numerator use \(C^2=M_{\rho_f}+C+d_aI\) and
\(GE_{12}+E_{12}G_1=H_f\); the two traces add to
\(\tr(E_{12}S_f)=e_\Phi\).
The last numerator is
\[
\tr\!\left(
 H_f\{E_{12}S_f(G+d_aI)+G_1S_f(I+E_{12})\}\right)
      =(d_a+p_\Phi)e_\Phi+t_fb_\Phi.
\]
These three identities give \eqref{eq:even-nonmatching-63}. Its polar form is nondegenerate because \(\gamma_f\ne0\), so this plane complements the full three-dimensional radical.

The same affine origin \eqref{eq:even-nonmatching-55} is valid. Its constant is again \(B_f^2(t_f+1)\), and its linear term on the plane is \(B_fy\). The linear term $B_fy$ follows directly from \eqref{eq:even-nonmatching-51}: the two linear coefficients are
\[
\tr\!\left(
 C(Z_*Y_i+Z_iY_*+B_fZ_i)\right)
      =\begin{cases}0,&i=1,\\B_f,&i=2.\end{cases}
\]
Substituting \eqref{eq:even-nonmatching-59} and \eqref{eq:even-nonmatching-62} gives these equalities. Equivalently the cross term reduces to
\(\tr(C[Y_*,Z])=\tr([C^2,Y_*]X)\);
the lower-left block of \([C^2,Y_*]\) is \(B_f(I+E_{12})\), and the upper-right block of \(X=xX_1+yX_2\) has the required trace \(y\). This records the affine term explicitly.

Sum first over \(x\). Absolute-trace orthogonality selects
\(y=1/\sqrt{\gamma_f}\) and contributes \(q\). The three-dimensional radical contributes \(q^3\). Combining \eqref{eq:even-nonmatching-61}, the constant, and \(h_c(B_f)^2=\Psi(t_fB_f^2)\), gives
\begin{equation}
\widehat{\mathfrak A}(B_f,0)
  =q^{-2}h_c(B_f)\Psi(B_f^2)\Psi(D_0),
 \qquad
 D_0=
 \begin{cases}
 d_a+p_\Phi,&t_f=0,\\
 d_a+e_\Phi/t_f,&t_f\ne0.
 \end{cases}
\label{eq:even-nonmatching-66}
\end{equation}
For \(t_f\ne0\), the reduction of the last square term uses
\[
 \frac{B_f^2}{\gamma_f}
    =\frac{e_\Phi}{t_f}+p_\Phi+\frac{t_fb_\Phi}{e_\Phi}.
\]

The sign comparison with \eqref{eq:even-nonmatching-43} uses the quadratic polynomial of \(c\) over \(k_2\):
\(g(Z)+\omega_f(Z+a)+n_z\), where \(\omega_f=\delta_f+1\).
Taking its norm to \(k\) gives
\begin{equation}
p_\Phi=\Tr_{k_2/k}(\omega_fa+n_z)
                  +N_{k_2/k}\omega_f,\qquad
 e_\Phi=\Tr_{k_2/k}(\omega_f^qn_z).
\label{eq:even-nonmatching-67}
\end{equation}
The absolute traces of \(d_a\) over \(k\) and of \(h_{\mathrm{AS}}\) over \(k_2\) are both one. If \(t_f=0\), then \(\omega_f\in k\), \(v_B^2=\omega_f\), and
\[
p_\Phi=\omega_f+\omega_f^2+
                      \Tr_{k_2/k}n_z,\qquad
 v_B^2\omega_fh_{\mathrm{AS}}=n_z+h_{\mathrm{AS}}.
\]
These identities give
\(\Psi(d_a+p_\Phi)=\Psi_K(v_B^2\omega_fh_{\mathrm{AS}})\).
If \(t_f\ne0\), \eqref{eq:even-nonmatching-57} gives
\[
v_B^2\omega_fh_{\mathrm{AS}}
      =h_{\mathrm{AS}}+\omega_f^qn_z/t_f,
\]
and \eqref{eq:even-nonmatching-67} gives
\(\Psi(d_a+e_\Phi/t_f)=\Psi_K(v_B^2\omega_fh_{\mathrm{AS}})\).
Thus \eqref{eq:even-nonmatching-66} equals \eqref{eq:even-nonmatching-43}, with the complete sign, in every case.

The common coefficient is nonzero. Equation \eqref{eq:even-nonmatching-38} therefore forces
\(\Delta_{\mathrm{cmp}}=1\), proving \eqref{eq:even-nonmatching-49} for every pair of refinements.
\end{proof}

\begin{proof}[Proof of Theorem~\ref{thm:even-nonmatching-quadratic}]
Lemmas~\ref{lem:even-common-jpss},
\ref{lem:even-repeated-comparison}, and
\ref{lem:even-degree-four-comparison} give
\[
 \eps_F(s,\pi\times\tau_\eta,\psi_m)
       =\mathcal C\mathfrak A=\mathcal C\mathfrak W,
\]
where \(\mathfrak W\) is \eqref{eq:even-nonmatching-33} for a
repeated quadratic residue and \eqref{eq:even-nonmatching-37}
for a degree-four residue. Their independent Weil calculations,
with the full field scalar from
Lemma~\ref{lem:even-field-normalization}, give
\begin{equation}\label{eq:even-nonmatching-70}
 \eps_F\!\left(s,\Sigma_\pi\otimes
             \Ind_{W_K}^{W_F}\eta,\psi_F\right)
 =\Xi_\pi(g(H))^{-1}\eta(f(x))^{-1}
        q^{8m(1/2-s)}\mathfrak W.
\end{equation}
Indeed the two Mackey terms have ordinary coefficients \(H+x\)
and \(H+x^\sigma\). In the unramified quartic case their
middle sums are the two Tate sums in
Lemma~\ref{lem:even-degree-four-comparison}, reduced by the norm
Gauss identity as in Lemma~\ref{lem:even-repeated-comparison}
when the leading residue is quadratic. In period two the exact
rank-two formula \eqref{eq:even-nonmatching-27} gives those
middle sums throughout \(r_0<2m\). The two additive trace
phases cancel; the two degree-four induction signs have product
one, and the quadratic induction constants in period two occur
to rank two. No field-unit or uniformizer value is discarded.

Lemma~\ref{lem:even-field-normalization} converts
\eqref{eq:even-nonmatching-70} to \(\mathcal C\mathfrak W\)
at \(\psi_m\), cancelling both its uniformizer monomial and
its spectral power. For \(\psi=\psi_m(b_\psi\,\cdot)\), both
sides consequently equal
\[
 \mathcal C\mathfrak W\,
 \omega_\pi(b_\psi)^2\omega_{\tau_\eta}(b_\psi)^4
             |b_\psi|_F^{8(s-1/2)},
\]
by equality of the central characters and determinants.

Each Mackey constituent has break \(m>0\): disjointness of the
leading orbits prevents cancellation, and in period two the
minimal rank-two break \(r_0/2\) is strictly smaller than \(m\).
The rank-eight tensor therefore has Swan conductor \(8m\),
Artin conductor \(8m+8\), and no inertia invariants.
The automorphic Euler factors are one because the supercuspidal
ranks are unequal. Applying the same argument to contragredient
labels proves the dual comparison and the asserted dual Euler
factors.
\end{proof}

\subsection{Unramified quadratic tests of unequal depth}

Above the quartic break the quadratic character can have a regular leading residue or a dominant scalar part. Below it the quartic leading character determines the support.

\subsubsection{The quadratic break is higher}

\begin{lemma}[Ordinary projection in a weighted flag]
\label{lem:weighted-quartic-ordinary-vector}
Let $A$ be an integral cyclic quartic multiplication operator, put
$H=T^{-m}A$ with $m\ge0$, and use the power basis
$(1,A,A^2,A^3)$.  Suppose a quartic representation has a Whittaker
vector $v_m$ with value one, left generic character
$\psi_F(T^{-m}(n_{12}+n_{23}+n_{34}))$, and right ordinary
character
\[
 u\longmapsto\psi_F(\tr(H(u-I))),
 \qquad u\in \mathsf K_{b_m}^{(4)},\qquad b_m=\lfloor m/2\rfloor+1.
\]
Let $m_\eta>m$ be odd and put
$d_{\mathrm{wt}}=m_\eta-m$,
$\ell_\eta=(m_\eta+1)/2$, and
$A_\eta=T^{d_{\mathrm{wt}}}A$.
In the power basis of $A_\eta$, the ordinary probability projector
on $\mathsf K_{\ell_\eta}^{(4)}$ has a nonzero image of Whittaker value one.
Its character is
\[
 {\varkappa}\longmapsto
 \psi_F(T^{-m_\eta}\tr(A_\eta({\varkappa}-I))).
\]
If $u\in\OO_F[A_\eta]^\times$ acts on $v_m$ by a scalar,
that same scalar acts on the projected vector.
\end{lemma}

\begin{proof}
The basis change is
\[
 S=\diag
 (1,T^{d_{\mathrm{wt}}},T^{2d_{\mathrm{wt}}},
 T^{3d_{\mathrm{wt}}}).
\]
In the conjugate realization $\pi^S(g)=\pi(SgS^{-1})$,
the initial Whittaker function has value one and left character
$\psi_{4,m_\eta}$: each simple upper-root entry is multiplied
by $T^{-d_{\mathrm{wt}}}$.
The inequality $\ell_\eta\ge b_m$ holds for both parities of $m$.

The proposed ordinary character is a group character because
$2\ell_\eta=m_\eta+1$.  Every element of
$\mathsf K_{\ell_\eta}^{(4)}$ has a unique Gauss factorization
$nb$, with $n\in N_4\cap \mathsf K_{\ell_\eta}^{(4)}$ and
$b\in B_4^-\cap \mathsf K_{\ell_\eta}^{(4)}$.
Its coordinate Jacobian is a unit, so the probability measure
is the product of the two probability measures.
The lower $(i,j)$ entry of $SbS^{-1}$ has depth at least
$\ell_\eta+(i-j)d_{\mathrm{wt}}$; the diagonal depth is
$\ell_\eta$.  Thus $SbS^{-1}\in \mathsf K_{b_m}^{(4)}$, where its ordinary character is known.

In the power basis, the only entries of $A_\eta$ below the
diagonal are the three subdiagonal entries, all equal to one.
The projector therefore reduces exactly to
\[
 \int_{N_4\cap \mathsf K_{\ell_\eta}^{(4)}}
       \psi_{4,m_\eta}(n)^{-1}\pi^S(n)v_m\,dn,
 \qquad \vol(N_4\cap \mathsf K_{\ell_\eta}^{(4)})=1.
\]
Left generic equivariance gives Whittaker value one.
Finally, a unit of $\OO_F[A_\eta]$ commutes with $A_\eta$,
normalizes the ordinary group, and fixes its character.
It commutes with the projector, proving the assertion about its
scalar action.
\end{proof}

\begin{theorem}[Dominant quadratic tests of odd Swan conductor]
\label{thm:dominant-odd-quadratic-test}
Let $F$ have characteristic two and let $K/F$ be unramified quadratic.
Let $(\pi,\Sigma_\pi)$ be a canonical quartic pair of integral depth
$m\ge0$ as in Definition~\ref{def:integral-quartic-pairs}.
Let $\rec_{2,F}(\tau_\eta)=\Ind_{W_K}^{W_F}\eta$, with
$m_\eta=\Sw(\eta)>m$ odd and leading residue outside $k$.
Then the local-factor comparison holds for
$\pi\times\tau_\eta$, including duals, for every spectral parameter
and every nontrivial additive character.
Both Euler factors are one, and the tensor Swan conductor is
$8m_\eta$.
\end{theorem}

\begin{proof}
Choose a cyclic coefficient $H$ for the quartic type and put
$A=T^mH$.
For the unramified quartic with tame lower label, choose the same
integral auxiliary coefficient as in
Theorem~\ref{thm:odd-nonmatching-quadratic}.
At depth zero choose $H=A\in\OO_L^\times$ with residue
degree four and the normalized Green Whittaker vector.
For period two write
$H=C+\beta_0$ and
$\xi_E=\lambda_0(\xi\circ N_{E/K})$.
The ordinary vectors cited above have level $b_m=\lfloor m/2\rfloor+1$ in the power basis.
At depth zero this is $\mathsf K_1^{(4)}$, on which both the type action
and the ordinary character are trivial.
For period two, Lemma~\ref{lem:integral-period-two-companion-vector}
covers all $r_0<2m$.

Put $d_{\mathrm{wt}}=m_\eta-m$ and
$A_\eta=T^{d_{\mathrm{wt}}}A$.
Choose $x=T^{-m_\eta}X$ as an ordinary coefficient of $\eta$,
and define
\[
 \begin{gathered}
 \Phi_\eta(Z)=\det_F(Z-A_\eta),\qquad
 g_X(Z)=(Z-X)(Z-X^\sigma),\\
 \rho_\eta=g_X(A_\eta),\qquad
 B_{\Phi_\eta}=\Phi_\eta(X).
 \end{gathered}
\]
The reduction of $\Phi_\eta$ is $Z^4$, while the reduction of
$g_X$ is irreducible quadratic.  They are coprime.
Lemma~\ref{lem:weighted-quartic-ordinary-vector} supplies the
value-one ordinary vector at depth $\ell_\eta$.
The passage to $(1,A_\eta,\rho_\eta,A_\eta\rho_\eta)$ is the
neutral monic-polynomial basis change used in
Theorem~\ref{thm:odd-nonmatching-quadratic}.

The derivation of \eqref{eq:odd-nonmatching-unit-coefficient}
uses only these ordinary and generic laws, quadratic compact
support, and coprimality of the two polynomials.  All those
hypotheses have now been verified.
Its primitive-column congruence forces central valuation zero;
there is one unit coset, of the original quotient volume.
The column volume is
$q^{m_\eta+1-2\ell_\eta}=1$.
Therefore \eqref{eq:odd-nonmatching-unit-coefficient}, with column volume one, gives
\[
 \eps_F(s,\pi\times\tau_\eta,\psi_{m_\eta})
   =W_\eta^{(4)}(M_{\rho_\eta}^{-1})
                       \eta(B_{\Phi_\eta})^{-1},
 \qquad \psi_{m_\eta}=\psi_F(T^{-m_\eta}\,\cdot).
\]

With $c_X=XX^\sigma\in\OO_F^\times$,
\[
 \rho_\eta
  =c_X+T^{d_{\mathrm{wt}}}(X+X^\sigma)A
          +T^{2d_{\mathrm{wt}}}A^2
  \in c_X(1+T^{d_{\mathrm{wt}}}\OO_F[A]).
\]
It commutes with the initial ordinary projector.
At even top or even lower conductor it also commutes with the
normalized middle operators: its residue is scalar,
and the trace correction is zero by
\[
 \tr(H\rho_\eta Y\rho_\eta^{-1})
       =\tr(HY).
\]
At a middle depth $e$, the further product errors have depth
$2e+d_{\mathrm{wt}}>2e$.
Thus its action on the unramified quartic type is
$\Gamma(\rho_\eta)$.
For the Green type this is its scalar residue central character.
For period two its principal part lies in
$U_E^1\subset H_4^1$, with scalar $\xi_E$;
its residue in $k^\times$ acts trivially on every normalized
middle factor.  Its action is therefore $\xi_E(\rho_\eta)$.
Lemma~\ref{lem:weighted-quartic-ordinary-vector} preserves these
eigenvalues on the new vector.  The automorphic factor is
\[
 \mathcal C_\eta=
 \begin{cases}
 \Gamma(\rho_\eta)^{-1}\eta(B_{\Phi_\eta})^{-1},&d=4,\\
 \xi_E(\rho_\eta)^{-1}\eta(B_{\Phi_\eta})^{-1},&d=2.
 \end{cases}
\]

For the independent Weil calculation put
$g(Z)=(Z-x)(Z-x^\sigma)$ and $f(Z)=\det_F(Z-H)$.
The Mackey labels for $d=4$ are
$\Gamma(\eta\circ N_{L/K})$ and
$\Gamma(\eta^\sigma\circ N_{L/K})$.
Both have odd Swan conductor $m_\eta$, so the one-term Tate
calculation in Theorem~\ref{thm:odd-nonmatching-quadratic} gives
\[
 \Gamma(g(H))^{-1}\eta(f(x))^{-1}
                    q^{8m_\eta(1/2-s)}.
\]
For $d=2$, the two scalar twists of
$R_0=\rec_{2,K}(\Pi_0)$ have labels $\xi\eta$ and
$\xi\eta^\sigma$, again of odd Swan conductor $m_\eta$.
The rank-two Godement--Jacquet calculation in that theorem
applies because $r_0<2m<2m_\eta$; its exact hyperbolic sum is one.
It gives
\[
 \xi_E(g(H))^{-1}\eta(f(x))^{-1}
                    q^{8m_\eta(1/2-s)}.
\]
In both cases the two trace phases and the induction constants
cancel exactly.
Using $\rho_\eta=T^{2m_\eta}g(H)$ and
$B_{\Phi_\eta}=T^{4m_\eta}f(x)$, the determinant covariance
for $\psi_F\mapsto\psi_{m_\eta}$ changes these expressions into
$\mathcal C_\eta$.
The values $\det\Sigma_\pi(T)=-\Gamma(T)$ for $d=4$,
$\det\Sigma_\pi(T)=\xi_E(T)$ for $d=2$, and
$\omega_{\tau_\eta}(T)=-\eta(T)$ are retained; their exponents
two and four cancel the signs.

Each Mackey constituent has positive break $m_\eta$, proving
the asserted Swan conductor and vanishing of Weil inertia
invariants, including for the dual.  The unequal supercuspidal
ranks give the automorphic Euler factors equal to one.
For $\psi=\psi_{m_\eta}(b_\psi\,\cdot)$, both epsilon factors are
\[
 \mathcal C_\eta\,
 \omega_\pi(b_\psi)^2\omega_{\tau_\eta}(b_\psi)^4
                 |b_\psi|_F^{8(s-1/2)}.
\]
Equality of the central character and determinant proves the comparison for
every additive character.  Replacing the two field labels by their
contragredient labels gives the dual comparison.
\end{proof}

\begin{lemma}[The lower polarization and its principal-series realization]
\label{lem:dominant-even-polarization}
Let $(\pi,\Sigma_\pi)$ be a canonical quartic pair of integral depth
$m\ge0$ as in Definition~\ref{def:integral-quartic-pairs}.
Let $\tau_\eta$ be the unramified quadratic test with
$m_\eta=\Sw(\eta)=2\ell_\eta>m$ and leading residue outside $k$.
The weighted canonical quartic vector has ordinary and generic
projections of Whittaker value one at depths $\ell_\eta+1$ and
$\ell_\eta$, respectively. After removing the ordinary trace
and the field quasi-character, its finite Rankin--Selberg
coefficient is the same as that of the normalized principal series
$\Ind_{B_4^-}^{\GL_4(F)}(1,1,1,1)$.
\end{lemma}

\begin{proof}
Choose the cyclic coefficient $H$ and canonical vector as in the
proof of Theorem~\ref{thm:dominant-odd-quadratic-test}. Put
$A=T^mH$, $d_{\mathrm{wt}}=m_\eta-m$, and
$A_\eta=T^{d_{\mathrm{wt}}}A$. The weighted basis change is
$S=\diag(1,T^{d_{\mathrm{wt}}},
T^{2d_{\mathrm{wt}}},T^{3d_{\mathrm{wt}}})$.
The Gauss-factorization argument in
Lemma~\ref{lem:weighted-quartic-ordinary-vector} applies to the
ordinary projector on $\mathsf K_{\ell_\eta+1}^{(4)}$: its character is
multiplicative because $2\ell_\eta+2>m_\eta$, and every conjugated
lower factor lies in the original ordinary group. Denote its image
by $v_-$. Its Whittaker value is one.

We use the power basis of $A_\eta$. Its reduction $C$ is the regular
strictly lower nilpotent companion of $Z^4$. On this ordinary space
put
\[
 \mathsf D_C(Y)=
 \psi_F(-T^{-\ell_\eta}\tr
                   (A_\eta\widetilde Y))
 \pi^S(1+T^{\ell_\eta}\widetilde Y),
 \qquad Y\in M_4(k).
\]
The stronger inequality
$\ell_\eta\ge b_m=\lfloor m/2\rfloor+1$ implies that every lower
triangular lift at depth $\ell_\eta$, after conjugation by $S$,
already acts by the original ordinary character. Therefore
$\mathsf D_C(Y)v_-=v_-$ for every lower triangular $Y$.
This identity persists through the ordinary projector, since the
commutator errors have depth $2\ell_\eta+1>m_\eta$.

The exact multiplication law is
\[
 \mathsf D_C(Y)\mathsf D_C(Z)
   =\Psi(\tr(CYZ))\mathsf D_C(Y+Z).
\]
The radical is $k[C]$, of dimension four, and its complete
character is trivial. The lower triangular algebra has dimension
ten, contains the radical, and has trivial cocycle. The strictly
upper triangular algebra is an opposite isotropic complement of
dimension six. Finite Heisenberg uniqueness therefore makes the
cyclic module generated by $v_-$ one irreducible module of
dimension $q^6$, even if the ambient ordinary space has
multiplicity. Its lower fixed line is one-dimensional. The
Whittaker functional $\mathcal L_4$ is invariant under the
normalized upper operators and satisfies $\mathcal L_4(v_-)=1$.
Consequently the generic projection
\[
 v_+=q^{-6}\sum_{U\in\mathfrak n_4(k)}\mathsf D_C(U)v_-
\]
also has Whittaker value one.

Choose the ordinary coefficient $x=T^{-m_\eta}X$ of $\eta$, and put
\[
 g_X(Z)=(Z-X)(Z-X^\sigma),\qquad
 \rho_\eta=g_X(A_\eta),\qquad
 \Phi_\eta(Z)=\det_F(Z-A_\eta),\qquad
 B_{\Phi_\eta}=\Phi_\eta(X).
\]
Write $\Xi_\pi=\Gamma$ or $\xi_E$ for the corresponding field
quasi-character. The polynomial-unit identity in the proof of
Theorem~\ref{thm:dominant-odd-quadratic-test} depends only on the
residue polynomial and therefore applies to
\[
 \rho_\eta=XX^\sigma+
 T^{d_{\mathrm{wt}}}(X+X^\sigma)A+
 T^{2d_{\mathrm{wt}}}A^2.
\]
It acts on the original vector by $\Xi_\pi(\rho_\eta)$ and
commutes with the new ordinary projector. Thus
$\Xi_\pi(\rho_\eta)^{-1}\pi^S(M_{\rho_\eta})$ fixes $v_-$.
Conjugation of the normalized displacement operators has no affine
character, because $M_{\rho_\eta}$ commutes with the coefficient. Its residue is lower triangular and preserves the
lower polarization. Schur's lemma and its value on $v_-$ therefore
determine this intertwiner completely.

For the comparison, let $C_{\mathrm{nil}}$ be the strictly lower
shift matrix and take
$\pi_{\mathrm{ps}}=\Ind_{B_4^-}^{\GL_4(F)}(1,1,1,1)$, with
normalized induction. On $\mathsf K_{\ell_\eta+1}^{(4)}$ define
\[
 \theta_{\mathrm{nil}}({\varkappa})=
 \psi_F(T^{-m_\eta}\tr(C_{\mathrm{nil}}({\varkappa}-I))).
\]
This character is trivial on the intersection with $B_4^-$, so the
induced section
\[
 f_-(bk)=\delta_{B_4^-}(b)^{1/2}\theta_{\mathrm{nil}}(k),
 \qquad \operatorname{supp}(f_-)=B_4^-\mathsf K_{\ell_\eta+1}^{(4)},
\]
is well defined. Every lower middle lift fixes it: its modulus is
one and the conjugation error is above depth $m_\eta$. The trace subtraction is zero on these lower lifts. Right translation
by $g_X(C_{\mathrm{nil}})$ also fixes it exactly. This matrix is
lower triangular with unit scalar diagonal, and commutes with
$C_{\mathrm{nil}}$; its inducing character and modulus are one.

The Jacquet Whittaker integral of $f_-$ is supported on
$N_4\cap \mathsf K_{\ell_\eta+1}^{(4)}$, where its integrand is one.
Divide the functional by this positive Haar volume. It has value
one on $f_-$ and on its upper probability projection. Heisenberg
uniqueness now identifies the lower vector, upper
functional, generic projection, and polynomial-unit intertwiner
with these principal-series objects.

Move both models to the monic-quadratic companion basis used in
Lemma~\ref{lem:even-common-jpss}. Their reduced matrices are
identical, since $\bar\Phi_\eta=Z^4$. The polarization is transported
by this basis change. The derivation of
\eqref{eq:even-nonmatching-14} requires cyclicity and coprimality
with $\bar g_X$, which hold here; it does not require the residual
quartic coefficient to be invertible. The exact trace identity
\eqref{eq:even-nonmatching-20} cancels every higher ordinary phase.
After extracting the field values
$\Xi_\pi(\rho_\eta)^{-1}\eta(B_{\Phi_\eta})^{-1}$, the
unnormalized $q^4$-term finite sum is consequently identical in the
two models. Its column volume $q$ and quotient denominator $q^{-1}$
are already included in that formula. For the principal-series reference, multiplicativity and the
supercuspidality of the quadratic test make both Euler factors equal
to one. Its quotient of Rankin--Selberg integrals is
\(\eta(X^4)^{-1}\) times the common finite sum, since the reference
polynomial is \(Z^4\).
\end{proof}

\begin{theorem}[Dominant quadratic tests of even Swan conductor]
\label{thm:dominant-even-quadratic-test}
Let $F$ have characteristic two and let $K/F$ be unramified quadratic.
Let $(\pi,\Sigma_\pi)$ be a canonical quartic pair of integral depth
$m\ge0$ as in Definition~\ref{def:integral-quartic-pairs}.
Let $\rec_{2,F}(\tau_\eta)=\Ind_{W_K}^{W_F}\eta$, where
$m_\eta=\Sw(\eta)>m$ is even and the leading residue of $\eta$ is
outside $k$. Then, for every $s$ and every nontrivial additive
character $\psi$,
\[
 \begin{aligned}
 L(s,\pi\times\tau_\eta)
   &=L(s,\Sigma_\pi\otimes\rec_{2,F}(\tau_\eta)),\\
 \eps(s,\pi\times\tau_\eta,\psi)
   &=\eps(s,\Sigma_\pi\otimes\rec_{2,F}(\tau_\eta),\psi).
 \end{aligned}
\]
The comparisons also hold for the duals. Both Euler factors are
one, and the tensor Swan conductor is $8m_\eta$.
\end{theorem}

\begin{proof}
Retain the coefficients and field labels from the proof of
Lemma~\ref{lem:dominant-even-polarization}, and put
$\ell_\eta=m_\eta/2$ and
$\psi_{m_\eta}=\psi_F(T^{-m_\eta}\,\cdot)$. Define the complete
middle refinement and its normalized Gauss sum by
\[
 h_\eta(z)=\eta(1+T^{\ell_\eta}\widetilde z)^{-1}
       \psi_K(T^{-\ell_\eta}X\widetilde z),\qquad
 \mathcal G_\eta=q^{-1}\sum_{z\in k_2}h_\eta(z).
\]
Ordinary equivariance makes this independent of the lift; its
linear part is retained.

For the principal-series reference,
$\Phi_{\mathrm{nil}}(Z)=Z^4$, its polynomial-unit scalar is one,
and $B_{\Phi_{\mathrm{nil}}}=X^4$. Rankin--Selberg
multiplicativity and the exact quadratic Tate factor give
\[
 \eps_F(1/2,\pi_{\mathrm{ps}}\times\tau_\eta,\psi_{m_\eta})
  =\eps_F(1/2,\tau_\eta,\psi_{m_\eta})^4
  =\eta(X)^{-4}\mathcal G_\eta^4.
\]
The fourth powers of the unramified induction constant and of the
additive phase are one. The uniformizer value is retained
under the change to $\psi_{m_\eta}$. Dividing by
$\eta(X^4)^{-1}$ and applying
Lemma~\ref{lem:dominant-even-polarization} therefore gives the exact
automorphic factor
\begin{equation}
 \mathcal C_\eta=
 \Xi_\pi(\rho_\eta)^{-1}\eta(B_{\Phi_\eta})^{-1}
                     \mathcal G_\eta^4.
 \label{eq:dominant-even-coefficient}
\end{equation}
The determinant-unit support in
\eqref{eq:even-nonmatching-14} makes this expression independent
of $s$ for $\psi_{m_\eta}$.

For the independent Weil calculation, the unramified quartic case
has the two Mackey labels
$\Gamma(\eta\circ N_{L/K})$ and
$\Gamma(\eta^\sigma\circ N_{L/K})$. Since
$\ell_\eta\ge\lfloor m/2\rfloor+1$, the complete $\Gamma$-phase
is ordinary and cancels in both middle refinements. The exact norm
identity is
\[
 \mathcal G_{\eta\circ N_{L/K}}=-\mathcal G_\eta^2.
\]
Indeed rank-one induction gives
$\Ind_{W_L}^{W_K}(\eta\circ N)=\eta\oplus\eta\Delta_{L/K}$.
Its conductor-one unramified induction constant is $-1$, whereas
$\eps_K(\eta\Delta_{L/K})=(-1)^{m_\eta}\eps_K(\eta)
=\eps_K(\eta)$. The field and additive values cancel in the
two Tate formulas, giving the stated minus sign. Frobenius
conjugation preserves the normalized Gauss sum. The two middle
factors thus have product $\mathcal G_\eta^4$.

In period two, apply the exact rank-two Godement--Jacquet formula
\eqref{eq:even-nonmatching-27} to $\xi\eta$ and
$\xi\eta^\sigma$. Its hypothesis holds because
$r_0<2m<2m_\eta$; the inverse ordinary errors have positive
hereditary depth $2m_\eta-r_0$. The complete $\xi$-phase is ordinary
at $\ell_\eta$ and cancels. The two normalized middle sums are
therefore $\mathcal G_\eta^2$ and
$\mathcal G_{\eta^\sigma}^2$, again with product
$\mathcal G_\eta^4$.

The remaining field values, trace phases and spectral powers
are exactly those evaluated in
Theorem~\ref{thm:dominant-odd-quadratic-test}. In its notation the
product is
\[
 \Xi_\pi(g(H))^{-1}\eta(f(x))^{-1}
       \mathcal G_\eta^4 q^{8m_\eta(1/2-s)}.
\]
The two trace phases and induction constants cancel. The identities
$\rho_\eta=T^{2m_\eta}g(H)$ and
$B_{\Phi_\eta}=T^{4m_\eta}f(x)$, together with determinant
covariance, convert this product into
\eqref{eq:dominant-even-coefficient}. In particular the values
$-\Gamma(T)$, $\xi_E(T)$ and $-\eta(T)$ occur with the same even
exponents as in that theorem; none has been normalized away.

Each Mackey constituent has positive break $m_\eta$, so the Weil
tensor has Swan conductor $8m_\eta$ and no inertia invariants.
Unequal supercuspidal ranks give the automorphic Euler factors one.
For $\psi=\psi_{m_\eta}(b_\psi\,\cdot)$, the common epsilon factor
is
\[
 \mathcal C_\eta\,
 \omega_\pi(b_\psi)^2\omega_{\tau_\eta}(b_\psi)^4
                  |b_\psi|_F^{8(s-1/2)}.
\]
The central-character and determinant equality proves every additive normalization. Replacing the two field labels by their contragredient labels in the displayed product gives the dual comparisons.
\end{proof}

\subsubsection{Weighted quadratic vectors}

\begin{lemma}[Weighted quadratic ordinary vectors]
\label{lem:weighted-quadratic-ordinary-vector}
Let \(F=k((T))\) have characteristic two, let \(K/F\) be unramified
quadratic, and let \(\tau_\eta\) be the canonical representation of a
regular quasi-character \(\eta\) of \(K^\times\), of Swan conductor
\(h\ge0\). Assume \(h=0\), or that its leading residue is outside \(k\).
Let \(m>h\) be an integer, and put
\[
 \ell=\lceil m/2\rceil,\qquad b=\lfloor m/2\rfloor+1.
\]
For a cyclic ordinary coefficient \(H_\eta\) of \(\eta\), put
\(X=T^mH_\eta\) and let \(G=M_X\) in the basis \((1,X)\).
There is a Whittaker vector \(v_{\eta,m}\) with value one, right
ordinary character
\[
 u\longmapsto\psi_F(T^{-m}\tr(G(u-I))),
 \qquad u\in \mathsf K_b^{(2)},
\]
and the prescribed right generic character on
\(N_2\cap \mathsf K_\ell^{(2)}\).

If \(m=2\ell\), its normalized middle representation has coefficient
\(N_{21}=E_{21}\), radical \(k[N_{21}]\), and complete radical value
one. Before the upper generic projection, its ordinary vector is
fixed by all normalized lower-triangular displacements. Every
polynomial unit \(B\in\OO_F[X]^\times\) acts on that vector by
the value \(\eta(B)\).
\end{lemma}

\begin{proof}
Take the normalized vector \(v_h\) with ordinary group
\(\mathsf K_{b_h}^{(2)}\), \(b_h=\lfloor h/2\rfloor+1\), and generic
character \(\psi_h\). For \(h=0\), take the finite Green Whittaker
vector; its ordinary character on \(\mathsf K_1^{(2)}\) is trivial, and an
integral non-\(F\) coefficient supplies the cyclic basis.
Here the vector is taken in the indexed matrix coordinates. Even
if \(1,H_\eta\) does not span the maximal order, the only field
actions needed on this vector are by scalar units and by
\(1+T\OO_F[H_\eta]\subset\mathsf K_1^{(2)}\). On this latter subgroup the tame
label is trivial.
Put \(A_\eta=T^hH_\eta\), \(d_{\mathrm{wt}}=m-h\), and
\[
 M_{A_\eta}=\begin{pmatrix}0&n_\eta\\1&p_\eta\end{pmatrix},
 \qquad
 a_{\mathrm{wt}}=\diag(1,T^{d_{\mathrm{wt}}}).
\]
The weighted coefficient is
\[
 G=a_{\mathrm{wt}}^{-1}T^{d_{\mathrm{wt}}}
            M_{A_\eta}a_{\mathrm{wt}}
   =\begin{pmatrix}
      0&T^{2d_{\mathrm{wt}}}n_\eta\\
      1&T^{d_{\mathrm{wt}}}p_\eta
     \end{pmatrix},
 \qquad \bar G=N_{21}.
\]
Let \(w_m=\tau_\eta(a_{\mathrm{wt}}^{-1})v_h\) and
\(\mathcal L_m=\mathcal L_h\circ\tau_\eta(a_{\mathrm{wt}})\).
Then \(\mathcal L_m(w_m)=1\), and \(\mathcal L_m\) is generic for
\(\psi_m\).

Let \(E_G\) be the probability projector for the stated ordinary
character. For \({\varkappa}\in \mathsf K_b^{(2)}\), use
\[
 {\varkappa}=
 \begin{pmatrix}1&u\\0&1\end{pmatrix}
 \diag(a,d)
 \begin{pmatrix}1&0\\l&1\end{pmatrix},
 \quad
 u,l\in T^b\OO_F,\quad a,d\in1+T^b\OO_F.
\]
Conjugating the diagonal and lower factors by \(a_{\mathrm{wt}}\)
leaves them in the original ordinary group, since \(b\ge b_h\).
The upper factor is evaluated by left genericity at every
valuation. Its generic phase differs from the upper contribution
to \(\tr(G({\varkappa}-I))\) by \(u(d-1)\), of depth
\(2b>m\). The other terms are exactly the ordinary trace of
the diagonal and lower factors. Hence
\[
 \mathcal L_m(\tau_\eta({\varkappa})w_m)
   =\psi_F(T^{-m}\tr(G({\varkappa}-I))),
\]
and \(w_-=E_Gw_m\) has value one.

At even \(m=2\ell\), define
\begin{equation}
 \mathsf D_{\eta,m}(Y)=
  \psi_F(-T^{-\ell}\tr(G\widetilde Y))
       \tau_\eta(1+T^\ell\widetilde Y).
 \label{eq:reverse-quadratic-displacement}
\end{equation}
On the ordinary eigenspace these operators are independent
of the lift and have cocycle \(\Psi(\tr(N_{21}YZ))\).
Since \(h<m\), \(\ell\ge b_h\). Diagonal increments of depth
\(\ell\) act ordinarily on \(w_m\), and lower increments have
depth \(\ell+d_{\mathrm{wt}}\ge b_h\) in the original basis.
Their phases are exactly subtracted in
\eqref{eq:reverse-quadratic-displacement}. Thus the normalized displacements taken with
lower-triangular lifts fix \(w_m\), and also \(w_-\),
because \(\mathsf K_\ell^{(2)}\) normalizes the ordinary character on
\(\mathsf K_b^{(2)}\).

The radical is \(k[N_{21}]=\{aI+cN_{21}:a,c\in k\}\).
It is contained in the lower triangular space, so its complete
value on the generated finite component is one. Set
\begin{equation}
 v_{\eta,m}=q^{-1}\sum_{u\in k}
                \mathsf D_{\eta,m}(uE_{12})w_-.
 \label{eq:reverse-quadratic-upper-projection}
\end{equation}
The left Whittaker law gives value one for every summand, proving
the normalization and the right generic law. At odd \(m\),
\(b=\ell\), and the ordinary character already supplies that
generic law; take \(v_{\eta,m}=w_-\).

Finally, every polynomial unit \(B\) has scalar residue in the
field \(K\), since
\(X=T^{d_{\mathrm{wt}}}A_\eta\in T\OO_K\).
Its scalar residue and principal field-unit part act on the
original type vector by the value \(\eta(B)\), including
in the tame Green case. It centralizes \(G\), preserves the
companion lattice and its ordinary character, and therefore
commutes with \(E_G\). Consequently
\begin{equation}
 \tau_\eta(M_B)w_-=\eta(B)w_-.
 \label{eq:reverse-quadratic-field-value}
\end{equation}
\end{proof}

\begin{lemma}[Integral support from ordinary root laws]
\label{lem:weighted-quadratic-unit-support}
Let \(m,\ell,b\) be as in
Lemma~\ref{lem:weighted-quadratic-ordinary-vector}, and let
\[
 G=\begin{pmatrix}0&n\\1&p\end{pmatrix},
 \qquad n,p\in T\OO_F.
\]
Let \(W(g)=\mathcal L(\tau(g)v)\) be a Whittaker function for
\(\psi_m\), with the right ordinary character of \(T^{-m}G\)
on \(\mathsf K_b^{(2)}\), and with that same ordinary law on lower roots
of depth \(\ell\). Let \(B\in\GL_2(\OO_F)\)
centralize \(G\).
If \(W(g)\ne0\) and
\[
 g^{-1}e_1\equiv Be_1\pmod{T^\ell},
\]
then \(g\in N_2\mathsf K_\ell^{(2)}B^{-1}\). In particular,
\(|\det g|_F=1\). Suppose in addition that \(v\) satisfies the
right generic law on \(N_2\cap\mathsf K_\ell^{(2)}\).
If \(W(g)\ne0\) and
\(\mathbf r_2g\equiv\mathbf r_2\pmod{T^b}\), then
\(g\in N_2\mathsf K_b^{(2)}\).
\end{lemma}

\begin{proof}
Put \(g'=gB\) and \(v'=\tau(B^{-1})v\). The translated vector
retains the ordinary \(\mathsf K_b\)-character, since \(B\) centralizes
\(G\). It also retains the lower-root law of depth \(\ell\):
at even \(m\), \(\bar B\in k[N_{21}]^\times\), so conjugation fixes
the lower middle residue, and exact cancellation of the ordinary trace handles the difference of lifts. At odd \(m\)
the assertion is already part of the ordinary \(\mathsf K_\ell\)-law.
No upper-middle invariance of \(v'\) is asserted.
More explicitly, for \(L=lE_{21}\) the difference
\(BLB^{-1}-L\) has depth at least \(\ell+1\) and zero trace
against \(G\); its product with \(L\) has depth
\(2\ell+1>m\). Thus the ordinary phase is unchanged.

The column congruence becomes
\((g')^{-1}e_1\equiv e_1\pmod{T^\ell}\).
Writing \(g'=\left(\begin{smallmatrix}a&b'\\c'&d'\end{smallmatrix}\right)\),
this says
\[
 d'/\det g'\in1+T^\ell\OO_F,\qquad
 c'/\det g'\in T^\ell\OO_F.
\]
Thus
\[
 g'=n_2\diag(t',d')
       \begin{pmatrix}1&0\\l'&1\end{pmatrix},
 \quad
 t'=\det(g')/d'\in1+T^\ell\OO_F,\quad
 l'=c'/d'\in T^\ell\OO_F.
\]
Remove the lower factor with its exact ordinary phase.
Comparing right upper roots of depth \(b\) with left genericity
on the diagonal factor forces
\[
 t'/d'\equiv1\pmod{T^{m+1-b}}
             =1\pmod{T^\ell}.
\]
Hence \(d'\in1+T^\ell\OO_F\), and
\(g'\in N_2\mathsf K_\ell^{(2)}\), proving the first assertion.

For the second assertion the row congruence first gives
\(d=g_{22}\in1+T^b\OO_F\) and
\(l=g_{21}/d\in T^b\OO_F\).
We apply the same Gaussian factorization and root comparison to get
\(g\in N_2\mathsf K_\ell^{(2)}\). At odd \(m\) this is the conclusion.
At even \(m\), write the middle digit as \(I+T^\ell Y\).
The row condition gives \(\mathbf r_2Y=0\).
Both the vector and the functional are fixed by the normalized
upper displacements. Their coefficient vanishes unless
\[
 Y\in k[N_{21}]+\mathfrak n_2(k)
   =\left\{\begin{pmatrix}a&u\\c&a\end{pmatrix}:a,u,c\in k\right\},
\]
the orthogonal complement of the upper line for its commutator
pairing. Intersecting with \(\mathbf r_2Y=0\) leaves exactly
\(\mathfrak n_2(k)\). The left upper quotient therefore removes
the whole middle digit, giving \(N_2\mathsf K_b^{(2)}\).
\end{proof}

\begin{lemma}[The nilpotent quadratic middle operator]
\label{lem:quadratic-nilpotent-reference}
Retain the even-\(m\) vector of
Lemma~\ref{lem:weighted-quadratic-ordinary-vector}.
For a polynomial unit \(B\), write
\(\bar B=n_BI+e_BN_{21}\), \(n_B\ne0\), and put
\[
 \upsilon_B=\alpha_{\Psi}^{-1}
                 (\alpha_{\Psi} e_B/n_B)^{1/2},
 \qquad
 \Psi(z)=(-1)^{\Tr_{k/\mathbb F_2}(\alpha_{\Psi} z)}.
\]
Its complete normalized operator is
\begin{equation}
 \eta(B)^{-1}\tau_\eta(M_B)
    =\mathsf D_{\eta,m}(\diag(\upsilon_B,0)).
 \label{eq:quadratic-nilpotent-unit}
\end{equation}
The finite representation, its upper-fixed vector and normalized
functional, and these unit operators are also realized by a Whittaker section of the normalized principal series \(1\boxplus1\).
\end{lemma}

\begin{proof}
The radical \(k[N_{21}]\) has value one. The lower triangular
space modulo this radical is a Lagrangian, with fixed line
generated by \(w_-\), and the upper line is transverse to it.
The irreducible Heisenberg factor has dimension \(q\).
Put \(s_B=e_B/n_B\). For \(Y=(y_{ij})\),
\[
 \Ad(I+s_BN_{21})Y-Y
  =s_By_{12}I+
      (s_B\tr Y+s_B^2y_{12})N_{21}.
\]
The complete radical value and cocycle give
\begin{equation}
 \mathsf D_{\eta,m}(\Ad(I+s_BN_{21})Y)
   =\Psi(s_By_{12}^2)\mathsf D_{\eta,m}(Y).
 \label{eq:quadratic-nilpotent-affine-phase}
\end{equation}
Conjugating by the right side of
\eqref{eq:quadratic-nilpotent-unit} gives
\(\Psi(\upsilon_By_{12})=\Psi(s_By_{12}^2)\).
Thus it is the required intertwiner. Both that operator and the
normalized unit fix \(w_-\); the normalized unit does so by
\eqref{eq:reverse-quadratic-field-value}. This fixes the scalar
and proves \eqref{eq:quadratic-nilpotent-unit}. In particular its
action on the upper-fixed vector retains the affine phase
\eqref{eq:quadratic-nilpotent-affine-phase}.

For the reference, use lower Borel induction \(1\boxplus1\).
On the upper chart take
\[
 f_-\!\left(\begin{pmatrix}1&z\\0&1\end{pmatrix}\right)
       =1_{T^b\OO_F}(z)\psi_m(z).
\]
Divide the Jacquet functional by
\(\vol(T^b\OO_F)\), so its value at \(f_-\)
is one. The section has ordinary coefficient \(N_{21}\)
on \(\mathsf K_b^{(2)}\). Every normalized lower-triangular middle
displacement fixes it. Indeed the diagonal variation of \(z\)
has depth at least \(b+\ell=m+1\) and the lower root variation
at least \(2b+\ell\). Thus the ball and modulation are preserved
and the induction modulus is one on the unit pivots.

The unit \(n_BI+e_BN_{21}\) fixes this lower-polarization vector
as well. Its lower root changes \(z\) by a term of order \(z^2\),
and its scalar diagonal has trivial inducing character.
It consequently has exactly the normalized operator
\eqref{eq:quadratic-nilpotent-unit}. For later use at odd \(m\)
the same section with \(b=\ell\) has the ordinary law by
\(2b>m\). The equal-diagonal lower units still fix it, and no
middle projection is needed. Applying the probability
upper projector preserves Whittaker value one, just as in
\eqref{eq:reverse-quadratic-upper-projection}.
The radical, both fixed lines, the functional, and the
normalized unit operator therefore agree.

If the ordinary representation has a multiplicity space, use
the cyclic finite component generated by \(w_-\).
Equation~\eqref{eq:reverse-quadratic-field-value} fixes that vector, and covariance determines the unit action on its entire
Heisenberg span. After upper projection both vector and functional
lie in their respective one-dimensional fixed factors, and their
pairing is one. No multiplicity scalar remains.
\end{proof}

\subsubsection{Dominant scalar characters}

\begin{lemma}[Scalar twists of weighted quadratic vectors]
\label{lem:scalar-shifted-quadratic-middle}
Let \(F=k((T))\) have characteristic two and let \(K/F\) be
unramified quadratic. Let \(\zeta\) be a regular quasi-character of
\(K^\times\), of Swan conductor \(h\), regular tame or with leading
residue outside \(k\). Let \(\chi\) be a quasi-character of
\(F^\times\), of Swan conductor \(n>h\), and set
\(\eta=\zeta(\chi\circ N_{K/F})\).
Tensoring the weighted vector of
Lemma~\ref{lem:weighted-quadratic-ordinary-vector} by
\(\chi\circ\det\) gives a value-one vector of \(\tau_\eta\),
with its ordinary character at depth
\(b=\lfloor n/2\rfloor+1\) and its right generic character at depth
\(\ell=\lceil n/2\rceil\).

At even \(n\), its complete finite representation and its normalized
generic vector and functional are also realized by a section of the normalized principal series \(\chi\boxplus\chi\).
After division by the complete inducing values, polynomial units
whose multiplication matrices reduce to scalars have the identity action on the generated
finite component. The lower root at depth \(\ell\) has normalized
value one on that whole component.
\end{lemma}

\begin{proof}
Choose ordinary coefficients \(H_\zeta\) and \(C_\chi\), and
put \(Z_\zeta=T^nH_\zeta\), \(a_n=T^nC_\chi\), and \(a=\bar a_n\).
In the basis \((1,Z_\zeta)\), the weighted coefficient
\(G_0=M_{Z_\zeta}\) has residue \(N_{21}=E_{21}\).
The rank-two type twist law gives
\[
 \tau_\eta=\tau_\zeta\otimes(\chi\circ\det).
\]
On \(\mathsf K_b^{(2)}\), all quadratic determinant terms have depth
\(2b>n\). Thus the ordinary coefficient becomes
\(T^{-n}(G_0+a_nI)\), and the ordinary probability projector is
the same operator on the underlying vector space.
The twist is trivial on each root group, so it preserves both
Whittaker normalization and right genericity.

Suppose \(n=2\ell\), and let \(\mathsf D_0\) be the complete
nilpotent middle operators for the weighted \(\tau_\zeta\)-vector.
Set
\[
 R_\chi(u)=\chi(1+T^\ell\widetilde u)
             \psi_F(-T^{-\ell}a_n\widetilde u),\qquad u\in k.
\]
The exact determinant identity in rank two gives
\begin{equation}
 \mathsf D_\chi(Y)=
 R_\chi(\tr Y)\Psi(a\det Y)\mathsf D_0(Y),
       \qquad Y\in M_2(k).
 \label{eq:scalar-shifted-middle}
\end{equation}
Indeed
\[
 \det(1+T^\ell Y)
   =1+T^\ell\tr Y+T^{2\ell}\det Y,
\]
and the product error has depth \(3\ell>n\).
This retains the entire quadratic refinement \(R_\chi\).

The commutator pairing is unchanged by the scalar coefficient,
since \(\tr(a(YZ+ZY))=0\).
The radical is still \(k[N_{21}]\), but its complete value is
\begin{equation}
 \mathsf D_\chi(sI+tN_{21})=\Psi(as^2)I.
 \label{eq:scalar-shifted-radical}
\end{equation}
For a lower triangular matrix with diagonal entries \(u,v\), the
value on the lower-polarization vector is
\[
 R_\chi(u+v)\Psi(auv)=R_\chi(u)R_\chi(v).
\]
Upper displacements have trace and determinant zero, so their
operators and probability projector are unchanged.
In particular the lower radical direction \(kN_{21}\) still has
value one on the whole generated finite component.

For the reference, take the lower Borel section of \(1\boxplus1\)
from Lemma~\ref{lem:quadratic-nilpotent-reference}:
\[
 f_-\!\left(\begin{pmatrix}1&z\\0&1\end{pmatrix}\right)
      =1_{T^b\OO_F}(z)\psi_n(z),
 \qquad \psi_n=\psi_F(T^{-n}\,\cdot).
\]
Divide the Jacquet functional by
\(\vol(T^b\OO_F)\), and tensor the
representation by \(\chi\circ\det\).
The resulting section of \(\chi\boxplus\chi\) has exactly
\eqref{eq:scalar-shifted-middle},
\eqref{eq:scalar-shifted-radical}, and the same lower-polarization
character. Its upper probability projection still has value one.

For a polynomial unit \(B\in\OO_F[Z_\zeta]^\times\),
the weighted lower vector has \(\tau_\zeta\)-value
\(\zeta(B)\). After twisting, its value is
\begin{equation}
 \zeta(B)\chi(\det M_B)
      =\zeta(B)\chi(N_{K/F}B)=\eta(B).
 \label{eq:scalar-shifted-full-unit}
\end{equation}
Division by this value leaves the same normalized operator
as in the untwisted nilpotent module.
If \(\overline{M_B}\) is scalar, that operator is the identity by
\eqref{eq:quadratic-nilpotent-unit}. This condition concerns the
companion matrix. The residue of \(B\) in the field is always scalar.

The corresponding reference unit is lower triangular with equal
diagonal entries. Its untwisted Borel action fixes \(f_-\):
the fractional-linear change of \(z\) changes the modulation only
at depth \(2b>n\), and the unit pivots have induction modulus one.
Twisting gives its complete value \(\chi(\det B)\).
If its residue is scalar, its normalized action is again the
identity on the finite component.

Both vector and functional have the specified upper fixed line
and pairing one. On a possible multiplicity space use the cyclic
component generated by the lower vector. Its unit
eigenvalue and covariance determine the normalized unit action
on that component. Thus no multiplicity scalar remains.
\end{proof}

\begin{lemma}[Scalar shifts in the root support criterion]
\label{lem:scalar-shifted-quadratic-support}
The conclusions of
Lemma~\ref{lem:weighted-quadratic-unit-support}
remain valid when its coefficient \(G\) is replaced by
\(G+cI\), \(c\in\OO_F\), with the corresponding ordinary character. In particular they apply to the vectors of
Lemma~\ref{lem:scalar-shifted-quadratic-middle}.
\end{lemma}

\begin{proof}
Adding a scalar changes neither the upper and lower root traces,
nor the centralizer of \(G\), nor the commutator pairing of the
middle quotient. The lower-root law is unchanged in the scalar
twist because its determinant is one. Conjugating by a unit that
centralizes \(G+cI\) again preserves the ordinary trace.
The primitive-column Gaussian factorization and comparison of
upper roots in
Lemma~\ref{lem:weighted-quadratic-unit-support}
therefore give the same unit determinant and
\(N_2\mathsf K_\ell B^{-1}\) support.
For the original row condition, the orthogonal complement of the
upper line is still \(k[N_{21}]+\mathfrak n_2(k)\); its intersection
with \(\mathbf r_2Y=0\) is \(\mathfrak n_2(k)\).
The nontrivial scalar radical value in
\eqref{eq:scalar-shifted-radical} consequently introduces no
additional term. This proves the original \(N_2\mathsf K_b\) support as
well.
\end{proof}

\begin{theorem}[Dominant scalar characters in unramified quadratic tests]
\label{thm:scalar-dominant-unramified-test}
Let \(F=k((T))\) have characteristic two and let \(K/F\) be
unramified quadratic. Let \((\pi,\Sigma_\pi)\) be a canonical quartic
pair of integral depth \(m\ge0\) as in
Definition~\ref{def:integral-quartic-pairs}.
Let \(\chi\) be a quasi-character of \(F^\times\), of Swan
conductor \(n>m\), and let \(\zeta\) be a regular quasi-character of
\(K^\times\), of Swan conductor \(h<n\). Put
\[
 \eta=\zeta(\chi\circ N_{K/F}),\qquad
 \rec_{2,F}(\tau_\eta)=\Ind_{W_K}^{W_F}\eta.
\]
Then the automorphic and Weil local factors for
\((\pi,\tau_\eta)\) agree for every spectral parameter and every
nontrivial additive character, including the dual factors.
Both Euler factors are one, and the tensor Swan conductor is
\(8n\).
\end{theorem}

\begin{proof}
Absorb any successive lower \(F\)-scalar leading characters of
\(\zeta\) into \(\chi\), until \(\zeta\) is regular tame or has
leading residue outside \(k\). Since each such conductor is below
\(n\), the conductor of \(\chi\) remains \(n\).
This changes neither the character \(\eta\) nor the pair.
All coefficients below refer to this chosen factorization.

Choose ordinary coefficients \(H,H_\zeta,C_\chi\) for the
quartic type, \(\zeta\), and \(\chi\), respectively. In a depth-zero
case choose an integral cyclic coefficient, invisible on the
ordinary principal-unit group. Define
\[
 \begin{gathered}
 A=T^nH,\qquad \Phi(Z)=\det_F(Z-A),\qquad
 a_n=T^nC_\chi,\qquad Z_\zeta=T^nH_\zeta,\qquad
 X=a_n+Z_\zeta,\\
 A_\chi=A-a_nI,\qquad
 g_X(Z)=(Z-X)(Z-X^\sigma),\qquad
 \rho=g_X(A),\qquad B_\Phi=\Phi(X),\\
 \Xi_\pi=\Gamma\quad(d=4),\qquad
 \Xi_\pi=\xi_E\quad(d=2).
 \end{gathered}
\]
We use the weighted cyclic order \(\OO_F[A]\).
Its residue characteristic polynomial is \(Z^4\), while
\(M_{Z_\zeta}\) has residue \(N_{21}\) in the basis
\((1,Z_\zeta)\). Thus \(M_X\) has residue \(aI+N_{21}\),
where \(a=\bar a_n\ne0\). The polynomial units
\(A_\chi,\rho,B_\Phi\) are therefore invertible.
Put \(\ell=\lceil n/2\rceil\), \(b=\lfloor n/2\rfloor+1\),
and \(\psi_n=\psi_F(T^{-n}\,\cdot)\).

For odd \(n\), the weighted quartic vector is furnished by
Lemma~\ref{lem:weighted-quartic-ordinary-vector}.
For even \(n\), take the vector of Lemma~\ref{lem:dominant-even-polarization}.
The two cited vector lemmas use only \(n>m\), the original ordinary
law, and \(\ell\ge\lfloor m/2\rfloor+1\); they precede the choice
of test residue. They also apply to the canonical Green vector
at \(m=0\). The quadratic vector is the one from
Lemma~\ref{lem:scalar-shifted-quadratic-middle}.

The basis \((1,X)\) in the companion calculation differs from
\((1,Z_\zeta)\) by
\[
 Q_n=\begin{pmatrix}1&a_n\\0&1\end{pmatrix}.
\]
Conjugate the quadratic calculation by \(Q_n\), and the quartic
calculation by \(\diag(Q_n,Q_n)\).
Since \(Q_ne_1=e_1\) and \(\mathbf r_2Q_n=\mathbf r_2\), the two
root-support conditions are unchanged. The quartic change has
two equal simple-root entries and generic value one.
The quadratic upper group commutes with \(Q_n\).
The exact trace identity
\eqref{eq:even-nonmatching-20} is preserved by these changes.

In these coordinates the test coefficient is \(G_0+a_nI\), with
\(\bar G_0=N_{21}\).
Lemma~\ref{lem:scalar-shifted-quadratic-support}
therefore reduces the original row condition to \(N_2\mathsf K_b^{(2)}\).
Its complete ordinary phases cancel against the quartic phases,
and the original integral is the positive volume
\[
 C_0=\vol
       ((N_2\cap \mathsf K_b^{(2)})\backslash \mathsf K_b^{(2)}).
\]
In the dual integral the primitive-column condition is
\[
 g^{-1}e_1\equiv\operatorname{col}(B_\Phi)\pmod{T^\ell}.
\]
Here
\begin{equation}
 \overline{M_{B_\Phi}}=(aI+N_{21})^4=a^4I.
 \label{eq:scalar-dominant-test-unit}
\end{equation}
Translate by \(M_{B_\Phi}\). The translated vector retains its
ordinary character and its lower-root middle value one.
The support lemma gives
\[
 gM_{B_\Phi}\in N_2\mathsf K_\ell^{(2)},\qquad |\det g|_F=1.
\]
No compact-support claim for a projected test is required.

The rest is the exact volume computation in
Lemma~\ref{lem:even-common-jpss}.
The column volume is \(q^{n+1-2\ell}\).
At odd \(n\), \(b=\ell\), and one quotient class remains.
At even \(n\), the \(q^3\) classes are
\[
 (I+T^\ell Y)M_{B_\Phi^{-1}},
             \qquad Y\in M_2(k)/\mathfrak n_2(k),
\]
each of volume \(C_0\).
The column volume \(q\) changes their \(q^{-1}\sum_Y\) into the
unnormalized sum \eqref{eq:even-nonmatching-14}.
Every test operator in that sum is the operator
\eqref{eq:scalar-shifted-middle}.

Keep this quartic vector and replace only the test by
\(\chi\boxplus\chi\), using the section in
Lemma~\ref{lem:scalar-shifted-quadratic-middle}.
Its ordinary coefficient is \(a_nI+N_{21}\), its quadratic
polynomial is \((Z-a_n)^2\), and its quartic unit is \(A_\chi^2\).
For \(g(Z)=Z^2+pZ+u\) the change from powers to
\((1,A,g(A),Ag(A))\) is upper unitriangular with simple-root
entries \(0,p,p\), so preserves the generic functional.
The two changes agree modulo \(T\), since \(Z_\zeta\in T\OO_K\).
Indeed for a change \(S\), transport the representation by
\(x\mapsto SxS^{-1}\). The trace with \(S^{-1}AS\) on a lift
\(\widetilde Y\) is the original trace with \(A\) on
\(S\widetilde Y S^{-1}\). Thus the normalized middle operators
are transported by \(\Ad(\bar S)\), with no phase from higher
digits of \(S\). The upper averaging projectors agree, and the
matrices \(\bar N\) defining \(\mathcal Z(Y)\) in
\eqref{eq:even-nonmatching-11} agree by the same reduction.

The two quartic units satisfy
\[
 \rho A_\chi^{-2}
   =1-(Z_\zeta+Z_\zeta^\sigma)A_\chi^{-1}
            +N_{K/F}(Z_\zeta)A_\chi^{-2}
       \in1+T\OO_F[A].
\]
In the old power basis put \(A_0=T^mH\). Both
\(A_\chi\) and \(\rho\) belong to
\(\OO_F^\times(1+T^{n-m}\OO_F[A_0])\).
On the old vector their actions are the prescribed \(\Xi_\pi\)
values by the principal-unit calculation following
\eqref{eq:even-nonmatching-26} and the proof of
Theorem~\ref{thm:dominant-odd-quadratic-test}. This uses
\(U_E^1\subset H^1\) in period two and the identity residue
on each normalized Heisenberg factor at repeated unramified
residue. At \(m=0\) only the Green central character remains.
The ordinary projection preserves these values, since both
units centralize \(A\). Even for \(n=m+1\) one has
\(\ell\ge\lfloor m/2\rfloor+1\), so the lower lifts used at
even \(n\) lie in the old ordinary group.
For the generic projection use the ratio \(\rho A_\chi^{-2}\).
This unit centralizes the coefficient and commutes with its
ordinary probability projector. Residue one and exact trace
cancellation under conjugation make it commute with every middle
displacement and with the generic projector.
Its normalized action is consequently the identity on the
projected vector and its entire cyclic finite module, including
multiplicity. Thus the normalized quartic operators for \(\rho\)
and \(A_\chi^2\) agree.

The test unit has complete field value \(\eta(B_\Phi)\),
as in \eqref{eq:scalar-shifted-full-unit}.
For the reference,
\[
 B_{\mathrm{ref}}
   =\Phi(a_nI+N_{21})
   =\Phi(a_n)I+\Phi'(a_n)N_{21},
 \qquad \det B_{\mathrm{ref}}=\Phi(a_n)^2.
\]
Its inducing value is \(\chi(\Phi(a_n))^2\).
Both residual matrices are \(a^4I\), by
\eqref{eq:scalar-dominant-test-unit}.
After division by these complete values, the two test unit
operators are the identity on the same finite component.
At even \(n\), the entire finite representations agree by
\eqref{eq:scalar-shifted-middle}; at odd \(n\), there is one
ordinary quotient class. Thus in both parities the quotient
coefficients divided by their complete field values agree.

Rankin--Selberg multiplicativity evaluates the reference factor as
\[
 \eps_F(s,\pi\times(\chi\boxplus\chi),\psi_n)
   =\eps_F(s,\pi\otimes(\chi\circ\det),\psi_n)^2.
\]
Its Euler factor is one by multiplicativity of the standard
factor of the quartic supercuspidal twist.
The quartic and reference field scalars are respectively
\[
 \Xi_\pi(\rho)^{-1}\eta(B_\Phi)^{-1},
 \qquad
 \Xi_\pi(A_\chi^2)^{-1}\chi(\Phi(a_n))^{-2}.
\]
Hence
\begin{equation}
 \eps_F(s,\pi\times\tau_\eta,\psi_n)
   =
 \frac{\Xi_\pi(A_\chi)^2\chi(\Phi(a_n))^2}
      {\Xi_\pi(\rho)\eta(B_\Phi)}
 \eps_F(s,\pi\otimes(\chi\circ\det),\psi_n)^2.
 \label{eq:scalar-dominant-automorphic-factor}
\end{equation}

For the independent Weil calculation, put \(c=C_\chi\), \(z=H_\zeta\), \(x=c+z\), and
\[
 f_H(Z)=\det_F(Z-H),\qquad
 g_x(Z)=(Z-x)(Z-x^\sigma).
\]
The exact scalings are
\begin{equation}
 \begin{gathered}
 A_\chi=T^n(H-c),\qquad \rho=T^{2n}g_x(H),\\
 \Phi(a_n)=T^{4n}f_H(c),\qquad
 B_\Phi=T^{4n}f_H(x).
 \end{gathered}
 \label{eq:scalar-dominant-polynomial-scaling}
\end{equation}
In the unramified quartic case Mackey decomposition gives the
two labels
\[
 \Gamma(\zeta\circ N_{L/K})(\chi\circ N_{L/F}),\qquad
 \Gamma(\zeta^\sigma\circ N_{L/K})(\chi\circ N_{L/F}),
\]
with ordinary coefficients \(H+c+z\) and \(H+c+z^\sigma\).
Both have Swan conductor \(n\).
The standard parameter \(\Sigma_\pi\otimes\chi\) has label
\(\Gamma(\chi\circ N_{L/F})\), with coefficient \(H+c\).

At even \(n=2\ell\), both lower labels \(\Gamma,\zeta\) are
ordinary at depth \(\ell\), because their Swan conductors are
strictly below \(n\). The norm term of depth \(2\ell=n\) is killed
by \(\zeta\). After subtraction of their complete ordinary
traces, the middle refinement in each tensor constituent is
exactly the refinement of \(\chi\circ N_{L/F}\).
It is also the refinement in the standard parameter.
At odd \(n\), all three Tate calculations have no middle sum.

The two field values in the tensor factor multiply to
\[
 \Gamma(g_x(H))^{-1}\eta(f_H(x))^{-1}.
\]
The \(\chi\)-part uses the exact resultant identity
\[
 N_{L/F}(g_x(H))=N_{K/F}(f_H(x)).
\]
The additive phases have product
\(\psi_L(2H+2c+z+z^\sigma)=1\), and the two unramified
degree-four induction signs have product one.
Their spectral factor is \(q^{8n(1/2-s)}\).
The squared standard factor has the identical finite and spectral
factors, with field scalar
\[
 \Gamma(H+c)^{-2}\chi(f_H(c))^{-2}.
\]
Its additive phase and induction sign also square to one.
It follows that
\begin{equation}
 \frac{\eps_F(s,\Sigma_\pi\otimes
                         \Ind_{W_K}^{W_F}\eta,\psi_F)}
      {\eps_F(s,\Sigma_\pi\otimes\chi,\psi_F)^2}
   =
 \frac{\Xi_\pi(H+c)^2\chi(f_H(c))^2}
      {\Xi_\pi(g_x(H))\eta(f_H(x))}.
 \label{eq:scalar-dominant-weil-ratio}
\end{equation}

For period two put \(R_0=\rec_{2,K}(\Pi_0)\).
The Mackey terms are induced from
\[
 R_0\otimes\xi\zeta(\chi\circ N_{K/F}),\qquad
 R_0\otimes\xi\zeta^\sigma(\chi\circ N_{K/F}).
\]
Their scalar quasi-characters have Swan conductor \(n\), and
\(r_0<2m<2n\).
Use the rank-two standard comparison and the hereditary
calculation of \eqref{eq:even-nonmatching-27} and its odd
counterpart in Theorem~\ref{thm:odd-nonmatching-quadratic}.
Equivalently apply Lemma~\ref{lem:quadratic-high-scalar-gj},
whose proof uses only the standard integral and Tate's formula.
The required bound is \(n>r_0/2\). At even \(n\), \(m,h<n\)
put both lower characters in their ordinary range on
\(U_K^{n/2}\), leaving exactly the refinement of
\(\chi\circ N_{K/F}\) in both terms and in the standard factor.

Put \(P(Y)=N_{E/K}(Y+H)\). The two scalar arguments are
\(P(x),P(x^\sigma)\). Thus the \(\zeta,\zeta^\sigma\) terms
combine at
\(P(x)P(x^\sigma)^\sigma=P(x)P^\sigma(x)=f_H(x)\),
whereas \(P(x)P(x^\sigma)=N_{E/K}g_x(H)\) combines
the \(\xi\) terms with the two minimal labels. The same
identities hold for inseparable determinant norms. This gives
\(\xi_E(g_x(H))^{-1}\eta(f_H(x))^{-1}\). The squared
standard field value is
\(\xi_E(H+c)^{-2}\chi(f_H(c))^{-2}\).
The two complete minimal trace phases cancel.
The induction constants occur to rank two and give one.
The identical determinant and volume factors are
\(q^{8n(1/2-s)}\).
Thus \eqref{eq:scalar-dominant-weil-ratio} also holds for this
quartic candidate.

Finally let \(\tau_\zeta\) denote the representation of the lower
quadratic label. The two rank-eight determinants in
\eqref{eq:scalar-dominant-weil-ratio} are
\[
 \omega_\pi^2\omega_{\tau_\zeta}^4\chi^8,
 \qquad \omega_\pi^2\chi^8,
\]
respectively.
Changing \(\psi_F\) to \(\psi_n\) therefore multiplies the quotient
by
\[
 \omega_{\tau_\zeta}(T)^{-4n}=\zeta(T)^{-4n};
\]
their absolute-value factors cancel.
Substitution of
\eqref{eq:scalar-dominant-polynomial-scaling}
into \eqref{eq:scalar-dominant-weil-ratio} leaves the uniformizer monomial
\[
 \eta(T)^{4n}\chi(T)^{-8n}=\zeta(T)^{4n},
\]
because \(\eta(T)=\zeta(T)\chi(T)^2\).
This is canceled exactly by determinant covariance.
The quartic uniformizer values have already canceled between
their two numerator and denominator occurrences.
Consequently
\begin{equation}
 \eps_F(s,\Sigma_\pi\otimes
                       \Ind_{W_K}^{W_F}\eta,\psi_n)
   =
 \frac{\Xi_\pi(A_\chi)^2\chi(\Phi(a_n))^2}
      {\Xi_\pi(\rho)\eta(B_\Phi)}
        \eps_F(s,\Sigma_\pi\otimes\chi,\psi_n)^2.
 \label{eq:scalar-dominant-weil-factor}
\end{equation}
Every field value and sign has been retained.

The already proved standard comparisons in
Propositions~\ref{prop:unramified-quartic-character-comparison}
and~\ref{prop:period-two-gj-descent} identify the squared standard
factors in
\eqref{eq:scalar-dominant-automorphic-factor}
and~\eqref{eq:scalar-dominant-weil-factor}.
This proves the pair epsilon equality.
The determinant and central-character identities supply
every additive character.

The unequal supercuspidal ranks give trivial automorphic Euler
factors. On the Weil side the scalar character \(\chi\) has break
\(n\), greater than both lower breaks \(m,h\). Thus the tensor
has rank eight, break \(n\), and no inertia invariants.
Its Euler factor is one, and its Swan conductor is \(8n\).
Replacing $\chi$ by $\chi^{-1}$ and both Weil factors by their duals leaves the dominant break $n$ and the vanishing of inertia invariants unchanged; hence the dual assertions follow.
\end{proof}

\subsubsection{The quadratic break is lower}

\begin{theorem}[Unramified quadratic tests below the quartic break]
\label{thm:quartic-dominant-unramified-test}
Let \(F=k((T))\) have characteristic two and let \(K/F\) be
unramified quadratic. Let \((\pi,\Sigma_\pi)\) be a canonical quartic
pair of integral depth \(m>0\) as in
Definition~\ref{def:integral-quartic-pairs}. Let
\[
 \rec_{2,F}(\tau_\eta)=\Ind_{W_K}^{W_F}\eta
\]
be a quadratic supercuspidal parameter, where \(\eta\) is a regular quasi-character of Swan conductor \(0\le h<m\).
Then the automorphic and Weil local factors agree for every
spectral parameter and nontrivial additive character, including
the dual factors. Both Euler factors are one, and the tensor
Swan conductor is \(8m\).
\end{theorem}

\begin{proof}
If the leading residue of \(\eta\) is scalar over \(F\), successive
reciprocal scalar twisting reduces its conductor until its leading
residue is outside \(k\), or it is regular tame. These twists have
conductor below \(m\); they preserve the quartic leading coefficient
and introduce no pair-factor multiplier. It suffices to prove the
comparison in those two cases.
Choose cyclic ordinary coefficients \(H,H_\eta\) as in
Lemmas~\ref{lem:integral-unramified-companion-vector},
\ref{lem:integral-period-two-companion-vector} and
\ref{lem:weighted-quadratic-ordinary-vector}.
For a tame test choose \(H_\eta\) integral with residue outside \(k\).
For repeated quartic residue take \(H=C+\beta_0\), with \(C\) the
scalar coefficient and \(\beta_0\) the lower one. In the tame lower
case use an auxiliary integral \(\beta_0\) of residue outside \(k_2\).
It does not affect the ordinary law. Put
\[
 \begin{gathered}
 A=T^mH,\quad \Phi(Z)=\det_F(Z-A),\quad X=T^mH_\eta,\\
 g_X(Z)=(Z-X)(Z-X^\sigma),\quad
 \rho=g_X(A),\quad B_\Phi=\Phi(X),\\
 \Xi_\pi=\Gamma\quad(d=4),\qquad
 \Xi_\pi=\xi_E\quad(d=2).
 \end{gathered}
\]
We use the quartic companion basis \((1,A,\rho,A\rho)\) and the
quadratic basis \((1,X)\).
Take the canonical quartic ordinary and generic vector and the
weighted quadratic vector of
Lemma~\ref{lem:weighted-quadratic-ordinary-vector}.
Write \(\ell=\lceil m/2\rceil\) and \(b=\lfloor m/2\rfloor+1\).

The ordinary root calculation in
Lemma~\ref{lem:even-common-jpss}, and its odd version in the proof
of Theorem~\ref{thm:odd-nonmatching-quadratic}, give the original
row condition
\(\mathbf r_2g\equiv\mathbf r_2\pmod{T^b}\).
Lemma~\ref{lem:weighted-quadratic-unit-support} reduces its support
to \(N_2\mathsf K_b^{(2)}\). The two complete ordinary characters cancel,
so the original integral is exactly
\[
 C_0=\vol
       ((N_2\cap \mathsf K_b^{(2)})\backslash \mathsf K_b^{(2)}).
\]
In the dual integral the same matrix chart and right root laws give
\[
 \mathbf c\in(T^\ell\OO_F)^2,\qquad
 g^{-1}e_1\equiv\operatorname{col}(B_\Phi)\pmod{T^\ell}.
\]
Its column volume is \(q^{m+1-2\ell}\).
The quartic leading coefficient is invertible and \(\bar G=N_{21}\);
hence
\[
 \bar B_\Phi=\bar\Phi(0)I+\bar\Phi'(0)N_{21},
 \qquad \bar\Phi(0)\ne0.
\]
The exact lower-root law required by
Lemma~\ref{lem:weighted-quadratic-unit-support} holds on the
generated finite component: at even \(m\) its normalized middle
residue is in the radical \(k[N_{21}]\), of value one.
The lemma therefore gives
\[
 g\in N_2\mathsf K_\ell^{(2)}M_{B_\Phi^{-1}},\qquad |\det g|_F=1.
\]
This deduction does not use a compact-support claim for the
projected quadratic vector.

At odd \(m\), \(\mathsf K_\ell=\mathsf K_b\), so one quotient class remains.
At even \(m\), the classes are
\[
 (I+T^\ell Y)M_{B_\Phi^{-1}},
       \qquad Y\in M_2(k)/\mathfrak n_2(k).
\]
Every representative is an integral unit and normalizes \(\mathsf K_b\),
so each of the \(q^3\) classes has volume \(C_0\).
The factor \(q^{-1}\sum_{Y\in M_2(k)}\) is multiplied by the
column volume \(q\). The trace identity
\eqref{eq:even-nonmatching-20} holds with this same companion
coefficient and cancels all ordinary phases.
Thus the even coefficient is exactly the unnormalized finite
sum \eqref{eq:even-nonmatching-14}, with test coefficient
\(N_{21}\) and its complete normalized unit operator.

Compare the test with the normalized principal series \(1\boxplus1\)
constructed in Lemma~\ref{lem:quadratic-nilpotent-reference}.
Its ordinary coefficient is \(N_{21}\), with characteristic
polynomial \(Z^2\), and its quartic polynomial unit is \(A^2\).
The companion order is unchanged. The two monic-polynomial basis
changes are neutral upper unitriangular changes; their reductions
are the identity because the coefficients of \(g_X-Z^2\) lie in
\(T\OO_F\).
Moreover
\begin{equation}
 g_X(A)A^{-2}
   =1+(X+X^\sigma)A^{-1}+N_{K/F}(X)A^{-2}
       \in1+T\OO_F[A].
 \label{eq:reverse-quartic-principal-unit}
\end{equation}
Put \(u=\rho A^{-2}\). Its action on the compact type vector
is \(\Xi_\pi(u)\). For period two this follows from
\(U_E^1\subset H^1\) throughout \(r_0<2m\), including the
below-minimal and \(D=0\) cases. For a repeated-quadratic
unramified type, conjugation commutes with the lower
coefficient, the ordinary traces cancel exactly, and at lower
even conductor \(2e\) the remaining product errors have depth at
least \(2e+1\). For degree-four leading residue this is the
principal field-unit simple character. These are the complete
principal-unit calculations in
Lemma~\ref{lem:even-repeated-comparison}, following
\eqref{eq:even-nonmatching-26}. At odd top the projector is already ordinary, so the same
field value \(\Xi_\pi(u)\) survives.

The unit \(u\) commutes with the ordinary projector.
Its residue is one, and exact trace cancellation under conjugation
makes it commute with every normalized middle displacement and
with the generic projector. Its normalized action therefore fixes
the projected vector and its whole cyclic middle module,
including its multiplicity factor. Thus the normalized operators
for \(\rho\) and \(A^2\) agree; their field values are retained.

At odd \(m\), the quadratic ordinary vector has the value \(\eta(B_\Phi)\) by
\eqref{eq:reverse-quadratic-field-value}, whereas the reference
has value one. There is one quotient class.
At even \(m\), Lemma~\ref{lem:quadratic-nilpotent-reference}
identifies every test operator in the complete finite quotient,
including the affine phase of the \(B_\Phi\)-operator.
The quartic operators agree by
\eqref{eq:reverse-quartic-principal-unit}.
The normalized quotient coefficients are therefore equal in
both parities.

The principal-series section satisfies the support proof of
Lemma~\ref{lem:weighted-quadratic-unit-support}, so the same
original volume and dual quotient apply to it.
Rankin--Selberg multiplicativity gives its factor as
\(\eps_F(s,\pi,\psi_m)^2\).
Its field scalar is \(\Xi_\pi(A^2)^{-1}\), whereas the test scalar is \(\Xi_\pi(\rho)^{-1}\eta(B_\Phi)^{-1}\). Hence
\begin{equation}
 \eps_F(s,\pi\times\tau_\eta,\psi_m)
   =
 \frac{\Xi_\pi(A)^2}
      {\Xi_\pi(\rho)\eta(B_\Phi)}
       \eps_F(s,\pi,\psi_m)^2.
 \label{eq:quartic-dominant-automorphic-factor}
\end{equation}
The reference Euler factor is one by multiplicativity of the
standard factor of the quartic supercuspidal.

For the Weil factor, put \(x=H_\eta\),
\[
 g(Z)=(Z-x)(Z-x^\sigma),\qquad f(Z)=\det_F(Z-H).
\]
The exact polynomial scalings are
\begin{equation}
 \rho=T^{2m}g(H),\qquad B_\Phi=T^{4m}f(x).
 \label{eq:reverse-full-polynomial-scaling}
\end{equation}
Let \(P(Z)\) be the characteristic polynomial of \(H\) over \(K\)
in the quartic field, either \(L\) or \(E\). Then \(f=PP^\sigma\),
so the two test values combine by
\[
 \eta(P(x))\eta^\sigma(P(x^\sigma))=\eta(f(x)).
\]
Indeed \(P(x)=N(H+x)\) for the relative norm to \(K\), defined
by the determinant also when \(E/K\) is inseparable.
The character \(\eta\) is ordinary on \(U_K^\ell\), since \(h<m\).
At even \(m\), its entire inverse refinement on that group is one
after subtraction of its ordinary coefficient.
The quadratic term in the norm expansion has depth
\(2\ell=m>h\), so \(\eta\) is trivial on that term.
Thus neither \(\eta\circ N_{L/K}\) nor
\(\eta^\sigma\circ N_{L/K}\) changes the complete middle
refinement of \(\Gamma\). This includes tame \(\eta\).
At odd \(m\), the Tate calculation has no middle sum.

For the unramified quartic candidate, Mackey decomposition gives
the two labels
\[
 \Gamma(\eta\circ N_{L/K}),\qquad
 \Gamma(\eta^\sigma\circ N_{L/K}),
\]
with ordinary coefficients \(H+x\) and \(H+x^\sigma\), both of
Swan conductor \(m\).
The exact norm-polynomial identity multiplies their field values to
\[
 \Gamma(g(H))^{-1}\eta(f(x))^{-1}.
\]
Their additive phases multiply to
\(\psi_L(2H+x+x^\sigma)=1\), and their two unramified induction
signs have product one. Their finite product is the square of the
one for \(\Gamma\), by the complete refinement calculation.
Their spectral factor is \(q^{8m(1/2-s)}\).

The square of the standard Tate factor of
\(\Ind_{W_L}^{W_F}\Gamma\) has the same finite product and spectral
factor, with field value \(\Gamma(H)^{-2}\).
Its additive phase and induction sign also square to one.
Therefore
\begin{equation}
 \frac{\eps_F(s,\Sigma_\pi\otimes
                     \Ind_{W_K}^{W_F}\eta,\psi_F)}
      {\eps_F(s,\Sigma_\pi,\psi_F)^2}
   =
   \frac{\Xi_\pi(H)^2}
        {\Xi_\pi(g(H))\eta(f(x))}.
 \label{eq:quartic-dominant-weil-ratio}
\end{equation}

For the period-two candidate, put \(R_0=\rec_{2,K}(\Pi_0)\).
The two Mackey terms are induced from
\[
 R_0\otimes\xi\eta,\qquad R_0\otimes\xi\eta^\sigma.
\]
Their scalar top Swan conductor is \(m\).
At odd \(m\), use the hereditary rank-two GJ calculation in
the proof of Theorem~\ref{thm:odd-nonmatching-quadratic}; at even
\(m\), use \eqref{eq:even-nonmatching-27}.
Both apply throughout \(r_0<2m\).
Since \(\eta\) is ordinary at depth \(\ell\), their complete
scalar middle refinements are exactly those of \(\xi\).
Their finite product is therefore the square of the one for the
standard factor of \(\Sigma_\pi\).
The field values combine to
\(\xi_E(g(H))^{-1}\eta(f(x))^{-1}\).
The two minimal trace phases cancel, and the induction constants
occur to rank two and give one.
The determinant and volume factors again give
\(q^{8m(1/2-s)}\), proving
\eqref{eq:quartic-dominant-weil-ratio} in this case as well.

In that quotient, the determinant of the tensor differs from the
determinant of \(\Sigma_\pi\oplus\Sigma_\pi\) by
\(\omega_{\tau_\eta}^4\), and both have rank eight.
Changing \(\psi_F\) to \(\psi_m\) therefore multiplies the quotient by
\[
 \omega_{\tau_\eta}(T)^{-4m}=\eta(T)^{-4m}.
\]
The quadratic unramified sign disappears to exponent \(4m\).
Using \eqref{eq:reverse-full-polynomial-scaling}, this cancels
exactly the extra \(\eta(T)^{4m}\); the two
\(\Xi_\pi(T)^{2m}\) factors already cancel.
Hence
\begin{equation}
 \eps_F(s,\Sigma_\pi\otimes
                 \Ind_{W_K}^{W_F}\eta,\psi_m)
  =
 \frac{\Xi_\pi(A)^2}{\Xi_\pi(\rho)\eta(B_\Phi)}
       \eps_F(s,\Sigma_\pi,\psi_m)^2.
 \label{eq:quartic-dominant-weil-factor}
\end{equation}
Every uniformizer and principal-unit value has been retained.

The standard comparisons in
Propositions~\ref{prop:unramified-quartic-character-comparison}
and~\ref{prop:period-two-gj-descent} identify the squared standard
factors in
\eqref{eq:quartic-dominant-automorphic-factor}
and~\eqref{eq:quartic-dominant-weil-factor}.
This proves the pair epsilon equality at \(\psi_m\), for
every spectral parameter. The established determinant and
central-character identity gives every additive character.

The unequal supercuspidal ranks give both automorphic Euler
factors equal to one. On the Weil side the quartic break is \(m\)
and the quadratic break is smaller, so the tensor has rank eight,
break \(m\), and no inertia invariants.
Its Swan conductor is \(8m\), and its Euler factor is one.
Replacing every field label by its inverse preserves the two breaks and the inertia-invariant dimensions, giving the dual assertions. The initial reciprocal scalar reduction preserves both
tensor factors exactly and restores every regular unramified
quadratic label of depth below \(m\).
\end{proof}

\subsubsection{Reduction to matching unramified tests}

\begin{lemma}[Scalar cancellation and matching data]
\label{lem:unramified-quadratic-test-reduction}
Let \(K/F\) be unramified quadratic, with \(F\) of characteristic two.
Choose either family of canonical quartic pairs in
Definition~\ref{def:integral-quartic-pairs}. Assume that the local-factor
comparison holds for all matching data of that family in
Definition~\ref{def:matching-quadratic-families}, and for the depth-zero
pair when it occurs, for every spectral parameter and nontrivial
additive character, including the dual factors. Then it holds for
every pair in the chosen family and every regular quasi-character
\(\eta\) of \(K^\times\), with quadratic test parameter
\(\Ind_{W_K}^{W_F}\eta\). Both Euler factors are one.
\end{lemma}
\begin{proof}
Fix a canonical pair \((\pi,\Sigma_\pi)\) in the chosen family,
write \(m\) for its integral depth, and put \(h=\Sw(\eta)\).
The comparisons at unequal depths and disjoint leading residues have
already been proved. The remaining reductions retain full
quasi-characters, as follows.

If $m=h=0$, use the assumed depth-zero comparison. This case occurs only in the unramified-quartic family.
If $h<m$, apply
Theorem~\ref{thm:quartic-dominant-unramified-test}; its statement
includes every regular lower label, with scalar cancellations
already accounted for. If $h>m$ and the leading residue of
$\eta$ is outside $k$, apply
Theorem~\ref{thm:dominant-odd-quadratic-test} or
Theorem~\ref{thm:dominant-even-quadratic-test}, according to the
parity of $h$. If $h>m$ and that leading residue lies in $k$,
successive scalar cancellations give
$\eta=\zeta(\chi\circ N_{K/F})$ with $\Sw(\chi)=h$ and
$\Sw(\zeta)<h$, where $\zeta$ is regular tame or has leading
residue outside $k$. Apply
Theorem~\ref{thm:scalar-dominant-unramified-test}.
These dominant-test theorems also include $m=0$.

It remains to consider $h=m>0$. Suppose first that the test's
leading residue lies in $k$. Choose a quasi-character
$\chi$ of $F^\times$ of Swan conductor $m$ cancelling that last
graded character, and write
$\eta=\zeta(\chi\circ N_{K/F})$, with $\Sw(\zeta)<m$.
The factor $\chi\circ N_{K/F}$ is Galois invariant, so $\zeta$
remains regular. Transfer this scalar twist to the quartic
representation. Its leading residue is changed from $t$ to
$t+c$, with $c\in k$, and therefore remains outside $k$.
In the unramified quartic case the compact twist calculation
in the proof of Proposition~\ref{prop:unramified-quartic-character-comparison}
gives the label \(\Gamma(\chi\circ N_{L/F})\), still regular.
In period two use the extension argument of
Proposition~\ref{rev-period-shift}. It uses only
Lemma~\ref{lem:actual-shift} and the reference extensions
of \cite[\S5.6--5.8]{BH14}. Here \(K\) centralizes the
parameter and \(\det_F g=N_{K/F}\det_K g\) on the interior
group. Hence the scalar label becomes
\(\xi(\chi\circ N_{K/F})\) with \(\Pi_0,r_0\) unchanged,
including when \(t+c=t^\sigma\). The action at \(T I_4\)
again gains \(\chi(T^4)\). Thus
Theorem~\ref{thm:quartic-dominant-unramified-test} applies to
$(\pi\otimes\chi,\tau_\zeta)$. The exact twist laws for the
canonical types, the lower-rank correspondence, and pair factors
identify this pair with the original tensor comparison.

Now suppose the common-depth test has leading residue outside
$k$. If its quadratic Frobenius orbit is disjoint from the
quartic leading orbit, use
Theorem~\ref{thm:odd-nonmatching-quadratic} or
Theorem~\ref{thm:even-nonmatching-quadratic}. A degree-four
quartic leading residue is always in this case.

For a matching repeated quadratic leading residue, construct the
remaining data explicitly. In the unramified quartic case,
successively cancel every $k_2$-valued last graded coefficient of
$\Gamma$ by a norm pullback from $K$. Stop at the first coefficient
outside $k_2$, or at depth zero. This gives an identity of quasi-characters
\[
 \Gamma=\lambda(\xi\circ N_{L/K}),\qquad
 \Sw(\xi)=m,\qquad \Sw(\lambda)<m.
\]
At positive depth the remaining leading coefficient of $\lambda$
is outside $k_2$. At depth zero, $\lambda$ must be regular tame
over $K$: otherwise both factors would be invariant under
$\Gal(L/K)$, contradicting regularity of $\Gamma$.
Replacing $\eta$ by its Frobenius conjugate if necessary aligns
its leading coefficient with that of $\xi$. In characteristic
two the product $\zeta=\xi\eta$ then has Swan conductor less
than $m$. These are exactly the unramified-quartic data of
Definition~\ref{def:matching-quadratic-families}(1).
For period two the scalar label $\xi$ is already given; the same
Frobenius alignment and product $\zeta=\xi\eta$ give its
period-two matching family. We apply the assumed matching comparison in the chosen family.

Every cancellation above is an identity of quasi-characters,
with the residual label retaining the complete unit and
uniformizer values. Frobenius conjugation preserves the induced
quadratic parameter and representation. Scalar transfer preserves
the pair factors exactly. The cited results therefore give all
spectral parameters, additive characters, and dual factors.
\end{proof}

\section{Quadratic test vectors and local Fourier parameters}\runningguide{Part \thepart\quad\S\thesection\qquad Quadratic test vectors and local Fourier parameters}
\label{sec:shared-ramified-quadratic-tools}

Proposition~\ref{prop:ramified-quadratic-analytic-factor} computes the
Rankin--Selberg factor for a ramified quadratic test of smaller
slope. The local Fourier calculations give the corresponding
Weil parameters, their tensor factors, and their unramified
base change.

\subsection{Weighted vectors and the lower-test analytic integral}

\begin{lemma}[The weighted ramified quadratic vector]
\label{lem:weighted-ramified-quadratic-vector}
Let $F$ have characteristic two, let $\tau$ be a scalar-twist
minimal quadratic supercuspidal representation of positive odd
Swan conductor $r_\tau$, and let $m>r_\tau/2$ be an integer.
There is a Whittaker vector of value one for $\psi_m$
satisfying the ordinary and generic laws of
Lemma~\ref{lem:weighted-quadratic-unit-support}. At even $m$ its
normalized finite component has coefficient $E_{21}$ and trivial
radical character. Its lower-polarization vector has the type-field eigenvalue on every polynomial unit. These assertions
allow an inseparable quadratic type field.
\end{lemma}

\begin{proof}
Write $r_\tau=2a_\tau-1$. Choose the minimal type coefficient in
the form $\beta_\tau=T^{-a_\tau}\varpi_\tau$, where
$\varpi_\tau$ is a uniformizer of the type field $E_\tau$.
In the basis $(1,\varpi_\tau)$, use
\[
 \mathfrak A_\tau=
 \begin{pmatrix}\OO_F&T\OO_F\\
                 \OO_F&\OO_F\end{pmatrix},
 \qquad
 \frP_\tau=
 \begin{pmatrix}T\OO_F&T\OO_F\\
                 \OO_F&T\OO_F\end{pmatrix}.
\]
Since the minimal Swan conductor is odd, the type is the
character of $J_\tau=E_\tau^\times(1+\frP_\tau^{a_\tau})$
given by
\[
 \Lambda_\tau(e(1+Y))=
 \vartheta_\tau(e)\psi_F(\tr(\beta_\tau Y)).
\]
Here $\vartheta_\tau$ is the type-field quasi-character; it is
not a proposed Weil inducing character. The compact-induction
Whittaker function is
\[
 W_0(nj)=\psi_{a_\tau}(n)\Lambda_\tau(j),\qquad
 \operatorname{supp}W_0=N_2J_\tau,\qquad W_0(1)=1.
\]
Indeed evaluation at the first basis vector shows
$N_2\cap J_\tau=N_2\cap(1+\frP_\tau^{a_\tau})$.
On this intersection the ordinary trace is precisely
$\psi_{a_\tau}$, so the compact-induction functional is well
defined and has the stated normalization.

Put $d_\tau=m-a_\tau\ge0$, $X=T^m\beta_\tau$, and
$S_\tau=\diag(1,T^{d_\tau})$. If
$n_\tau=N_{E_\tau/F}\varpi_\tau$ and
$p_\tau=\Tr_{E_\tau/F}\varpi_\tau$, then
$v_F(n_\tau)=1$ and $p_\tau\in T\OO_F$, including
$p_\tau=0$. In the basis $(1,X)$,
\[
 G=M_X=
 \begin{pmatrix}0&T^{2d_\tau}n_\tau\\
                 1&T^{d_\tau}p_\tau\end{pmatrix},
 \qquad\bar G=E_{21}.
\]
Conjugate the original vector and functional by $S_\tau$ and use
the ordinary probability projector on $\mathsf K_b^{(2)}$, where
$b=\lfloor m/2\rfloor+1$. The lower Gaussian factors, conjugated
back, belong to $1+\frP_\tau^{a_\tau}$: their diagonal
depth is at least $b\ge\lceil a_\tau/2\rceil$, and their lower
depth is at least $b+d_\tau\ge\lfloor a_\tau/2\rfloor$.
The upper factor is evaluated by the left Whittaker law.
The product error has depth $2b>m$. The projected vector therefore
has Whittaker value one and the ordinary character for
$T^{-m}G$. Its support is contained in
$N_2J_\tau^{S_\tau}\mathsf K_b^{(2)}$; no unramified compact-support
formula is being assigned to it.

If $m=2\ell$, then $\ell\ge\lceil a_\tau/2\rceil$.
Lifts in the lower triangular subgroup are consequently
ordinary before projection. After subtraction of the complete
trace their operators fix the lower vector obtained by ordinary
projection. The cocycle is
$\Psi(\tr(E_{21}YZ))$, and its radical
$k[E_{21}]$ has character one. The upper probability projector
retains Whittaker value one. As in
Lemma~\ref{lem:weighted-quadratic-ordinary-vector}, the lower
vector is the one before this last projection.

A polynomial unit $B\in\OO_F[X]^\times$ is a type-field unit, so its value on the original character type is
$\vartheta_\tau(B)$. It centralizes the coefficient and
normalizes the companion order, hence commutes with the ordinary
projector. Its normalized action fixes the lower vector.
Lemma~\ref{lem:quadratic-nilpotent-reference} then gives its complete
middle operator, with the affine character
\eqref{eq:quadratic-nilpotent-affine-phase} and the same scalar
normalization.
\end{proof}

\begin{proposition}[The analytic factor for a smaller ramified test]
\label{prop:ramified-quadratic-analytic-factor}
Let $(\pi,\Sigma_\pi)$ be a canonical quartic pair of integral depth
$m>0$ as in Definition~\ref{def:integral-quartic-pairs}.
Let $\tau$ be scalar-twist minimal of odd Swan
conductor $r_\tau<2m$, with type-field quasi-character
$\vartheta_\tau$ and coefficient $\beta_\tau$. Write
$\Xi_\pi=\Gamma$ or $\xi_E$, respectively. If $H$ is the cyclic
ordinary coefficient of $\pi$, put
\[
 f_H(Z)=\det_F(Z-H),\qquad
 g_\tau(Z)=\det_F(Z-\beta_\tau),
\]
using quartic and quadratic multiplication determinants. Then
\begin{equation}
 \eps_F(s,\pi\times\tau,\psi_F)
 =\frac{\Xi_\pi(H)^2}
        {\Xi_\pi(g_\tau(H))\vartheta_\tau(f_H(\beta_\tau))}
     \eps_F(s,\pi,\psi_F)^2.
 \label{eq:ramified-quadratic-analytic-factor}
\end{equation}
Both automorphic Euler factors, including the dual factors, are one.
\end{proposition}

\begin{proof}
Put $A=T^mH$, $X=T^m\beta_\tau$,
$\Phi(Z)=\det_F(Z-A)$, $g_X(Z)=\det_F(Z-X)$,
$\rho=g_X(A)$, and $B_\Phi=\Phi(X)$.
Lemma~\ref{lem:weighted-ramified-quadratic-vector} supplies all
hypotheses of Lemma~\ref{lem:weighted-quadratic-unit-support}.
The residual polynomials are coprime: $\bar\Phi(0)\ne0$, whereas
$\bar g_X=Z^2$. That lemma proves the unit-determinant
support and its exact quotient measures.
Lemma~\ref{lem:quadratic-nilpotent-reference} identifies the nilpotent test model with the principal-series test, after
extracting $\vartheta_\tau(B_\Phi)$.

The quartic ratio $\rho A^{-2}$ lies in
$1+T\OO_F[A]$. The principal polynomial-unit calculation
following \eqref{eq:even-nonmatching-26} fixes its complete
normalized action on the projected cyclic component, including
multiplicity. Comparing with the principal-series test and using
Rankin--Selberg multiplicativity therefore gives
\[
 \eps_F(s,\pi\times\tau,\psi_m)
  =\frac{\Xi_\pi(A)^2}
         {\Xi_\pi(\rho)\vartheta_\tau(B_\Phi)}
       \eps_F(s,\pi,\psi_m)^2.
\]
This uses one odd quotient class or the complete unnormalized
even middle sum, with its column volume already included.
The identities
$\rho=T^{2m}g_\tau(H)$ and
$B_\Phi=T^{4m}f_H(\beta_\tau)$ restore the field values.
In the quotient of the two epsilon factors, changing $\psi_F$ to
$\psi_m$ contributes
$\omega_\tau(T)^{-4m}=\vartheta_\tau(T)^{-4m}$.
This is exactly the extra factor in $\vartheta_\tau(B_\Phi)^{-1}$;
the two $\Xi_\pi(T)^{2m}$ factors cancel. This proves
\eqref{eq:ramified-quadratic-analytic-factor} for every $s$.
Unequal supercuspidal ranks give the Euler assertions.
\end{proof}

\subsection{Local Fourier parameters}

\begin{lemma}[The ordinary character after extension of constants]
\label{rev-constant-quadratic-type}
Let \(M/F\) be unramified. For a minimal quadratic type of positive
odd Swan conductor, extension of its ordinary coefficient to \(M\)
and norm pullback of its field character define a minimal quadratic
type over \(M\).
\end{lemma}
\begin{proof}
Write \(r=2a-1\) for the Swan conductor, \(E=F[\beta]\) for the
totally ramified quadratic type field, and \(\lambda\) for the field character. The field \(E'=EM\) is totally ramified quadratic
over \(M\), and \(E'/E\) is unramified, including when \(E/F\) is
inseparable. Write \(\frP_M\) for the radical of the
hereditary order of the extended lattice chain. The ordinary character
on \(1+\frP_M^a\) is
\(1+Y\mapsto\psi_M(\tr(\beta Y))\), with
\(\psi_M=\psi_F\circ\Tr_{M/F}\).
It is multiplicative because \(\beta\frP_M^{2a}\subset
\frP_M\) and \(\tr(\frP_M)\subset
\pp_M\). The group \(E'^\times\) normalizes it since
\(E'^\times\) preserves the chain up to translation and commutes with
\(\beta\).

The intersection of the field group with the ordinary group is
\(1+\pp_{E'}^a\). For \(z\in\pp_{E'}^a\), the norm
\(N_{E'/E}(1+z)\) agrees with
\(1+\Tr_{E'/E}z\) modulo \(\pp_E^{2a}\).
The original ordinary character is trivial on \(1+\pp_E^{2a}\).
On the intersection, therefore, \(\lambda\circ N_{E'/E}\) equals the
displayed ordinary character by transitivity of matrix trace under
extension of constants. This constructs the character of
\(E'^\times(1+\frP_M^a)\). The ordinary coefficient has
unchanged field valuation \(-r\), prime to the ramification index two.
The residue extension for \(E'/M\) is trivial. Thus the same
minimal-stratum criterion as over \(F\) applies, and compact induction
gives the minimal supercuspidal type over \(M\).
\end{proof}

\begin{lemma}[A conductor bound for quadratic local converse]
\label{rev-odd-bounded-converse}
Let two supercuspidals of \(\GL_2(F)\) have the same central character \(\omega\), the same conductor exponent \(2a+1\), and \(a(\omega)\le a\). If their scalar epsilon factors agree for all characters of conductor exponent at most \(a\), then the two representations are isomorphic.
\end{lemma}
\begin{proof}
Write \(c=2a+1\). We use the Kirillov models with additive character \(\psi_0(x)=\psi_F(Tx)\)
of conductor \(\OO_F\). Passing to this character preserves the
equalities by the central character hypothesis. In the common space
\(C_c^\infty(F^\times)\) the upper Borel acts identically. Write
\(w=\left(\begin{smallmatrix}0&1\\1&0\end{smallmatrix}\right)\),
\(f_0=1_{\OO_F^\times}\). The one-dimensional Mellin functional
equation, with arbitrary unramified variation, determines \(w\) on
every shell of each known unit-character line. In particular \(w f_0\)
is the same nonzero multiple of \(\omega(u)\) on \(x=T^{-c}u\) and
vanishes elsewhere. This follows either by comparing Laurent
coefficients in the functional equation or from its monomial
epsilon factor and the two trivial Euler factors.

For \(L>a\) choose \(t\) of valuation \(c-L\). The matrices satisfy
\(w n(t) w=B_t w n(t^{-1})\), with \(B_t\) upper triangular
(the signs coincide in characteristic two). The right side acting on
\(f_0\) is known: the function \(n(t^{-1})f_0\) only involves unit
characters of conductor at most \(\max(c-L,0)\le a\).
Consequently both actions of \(w\) agree on \(n(t)w f_0\).
They agree on its unit-torus translates as well, by the relation
for interchanging \(w\) with that torus and the common central character.
On the shell \(v(x)=-c\) its projection to each character \(\mu\) of
conductor \(L\) is nonzero: it is an ordinary primitive multiplicative
Gauss integral for \(\mu/\omega\) against an additive character of
conductor \(L\) on \(\OO_F\), and \(a(\mu/\omega)=L\).
Thus the Weyl actions agree on these character lines, then on all
their shells by diagonal translation. The Borel and \(w\) generate
\(\GL_2(F)\), so the two supercuspidals are isomorphic.
\end{proof}

\subsubsection{The Fourier parameter of a minimal quadratic type}

\begin{lemma}[Scalar factors below the minimal quadratic break]
\label{lem:quadratic-low-scalar-gj}
Let \(\tau\) be a scalar-minimal ramified quadratic supercuspidal of
Swan conductor \(r=2a-1\), with type field \(E\), ordinary coefficient
\(\beta\), and field character \(\zeta\). If a scalar character
\(\chi\) has Swan conductor \(m<r/2\) and ordinary coefficient \(C\)
(with \(C=0\) for a tame character), then
\[
 \eps(s,\tau\otimes(\chi\circ\det),\psi_F)
 =\zeta(\beta+C)^{-1}\chi(N_{E/F}(\beta+C))^{-1}
   \psi_F(\Tr_{E/F}\beta)q^{r(1/2-s)}.
\]
\end{lemma}
\begin{proof}
Let \(\frP\) be the radical of the period-two order of the
type. For the self-dual trace measure,
\[
 (\frP^a)^\perp=\frP^{1-a},\qquad
 \vol(\frP^a)=q^{1-2a}=q^{-r}.
\]
An Iwahori order has index \(q\) in the maximal order of volume
\(q^2\), and each radical step has index \(q^2\).
For \(Y\in\frP^a\), its trace is in
\(T^{\lceil a/2\rceil}\OO_F\) and its determinant is in
\(T^a\OO_F\). Since \(m\le a-1\), the determinant twist on
\(1+\frP^a\) is the ordinary character with coefficient
\(C\). Thus the twisted type has coefficient \(\beta_C=\beta+C\)
and field character \(\zeta(\chi\circ N_{E/F})\).

In the Godement--Jacquet equation \cite{GJ}, take a normalized type
matrix coefficient and
\[
 \Phi(1+Y)=\psi_F(-\tr(\beta_CY)),
 \qquad Y\in\frP^a,
\]
with zero extension. Its Fourier transform is
\[
 \widehat\Phi(Z)=q^{-r}\psi_F(\tr Z)
                 1_{\beta_C+\frP^{1-a}}(Z).
\]
Because \(v_E(\beta_C)=-r\), the support is
\(\beta_C(1+\frP^a)\). The ordinary characters cancel
in the original and dual integrals, leaving their common positive
group volume and the field value at \(\beta_C^{-1}\).
The trace of \(2C\) is zero, and the determinant weight gives
\(q^{-r}(q^r)^{3/2-s}=q^{r(1/2-s)}\).
The Euler factors of the supercuspidal and its dual are trivial.
This proves the formula, including tame and unramified \(\chi\).
\end{proof}

\begin{lemma}[Scalar factors above the minimal quadratic break]
\label{lem:quadratic-high-scalar-gj}
Let \(\tau\) be a scalar-minimal ramified quadratic supercuspidal of
Swan conductor \(r=2a-1\), with type field \(E\), coefficient \(\beta\)
and field character \(\zeta\). Let \(\chi\) have Swan conductor
\(m>r/2\), with ordinary coefficient \(C\). Then
\[
 \eps(s,\tau\otimes(\chi\circ\det),\psi_F)
 =\zeta(\beta+C)^{-1}\psi_F(\Tr_{E/F}\beta)
   \chi\bigl(N_{E/F}(\beta+C)/C^2\bigr)^{-1}
   \eps(s,\chi,\psi_F)^2.
\]
\end{lemma}
\begin{proof}
We use the period-two radical \(\frP\), and put
\(\beta_C=\beta+C\). On \(1+\frP^{m+1}\), both the type
and the determinant twist are ordinary: the trace has valuation at
least \(\lceil(m+1)/2\rceil\), and the determinant error has
valuation at least \(m+1\). In the Godement--Jacquet equation take
\[
 \Phi(1+Y)=\psi_F(-\tr(\beta_CY)),
 \qquad Y\in\frP^{m+1},
\]
with zero extension. The trace annihilator is \(\frP^{-m}\),
so the dual support is
\(\beta_C+\frP^{-m}=\beta_C(1+\frP^m)\).
The original type is ordinary on \(1+\frP^m\), since
\(m\ge a\), and its character cancels there. The field factor is
\(\zeta(\beta_C)^{-1}\chi(N\beta_C)^{-1}\), and the constant
additive factor is \(\psi_F(\Tr\beta)\), since
\(2C=0\). The Fourier volume and determinant weight are
\[
 q^{1-2(m+1)}(q^{2m})^{3/2-s}
                  =q^{2m(1/2-s)-1}.
\]
The remaining quotient \(\frP^m/\frP^{m+1}\)
has two residue coordinates.

If \(m=2e\), take \(Y=T^e\diag(u_0,u_1)\).
Its counting sum is \(qG_\chi^2\), where
\[
 G_\chi=q^{-1/2}\sum_{u\in k}
        \psi_F(CT^e\widetilde u)\chi(1+T^e\widetilde u)^{-1}.
\]
The rank-one Tate integral is
\(\eps(s,\chi,\psi_F)
 =\chi(C)^{-1}\psi_F(C)q^{m(1/2-s)}G_\chi\).
If \(m=2e+1\), choose a lattice shift \(\varpi_{\mathfrak A}\)
with \(\varpi_{\mathfrak A}^2=TI_2\), and take
\(Y=T^e\varpi_{\mathfrak A}\diag(u_0,u_1)\).
Then \(\tr Y=0\) and
\(\det(1+Y)=1+T^m u_0u_1\). Its counting sum is \(q\), since
\[
 q^{-1}\sum_{u_0,u_1\in k}\Psi(\overline{CT^m}u_0u_1)=1.
\]
The factor \(q\) in each counting sum cancels the extra \(q^{-1}\)
in the Fourier volume. For odd \(m\) the remaining middle factor
is the square of the rank-one value at the even Artin conductor
\(m+1\), where there is no middle sum. In both parities, combining
the field factor, Fourier volume and counting sum gives the stated
formula; \(\psi_F(C)^2=1\).
\end{proof}

\begin{lemma}[The split quadratic Fourier chart]
\label{rev-odd-chart}
Let \(A\) be a henselian discrete valuation ring of equal characteristic two with finite residue field \(k\). Compactify an affine plane over \(A\) to \(\mathbf P^1_A\times\mathbf P^1_A\). Take the extension by zero of a constructible complex from the generic affine plane to this compactification. Suppose that, after removing a rank-one character of the generic trait, its nearby cycles on the affine special plane are \(\AS_\Psi(cvw)\), with \(c\in k^\times\). The generic compact cohomology then contains an arithmetic Tate line in degree two, tensored with the removed character.
\end{lemma}
\begin{proof}
Let \(j\) denote the inclusion of the affine special plane, and \(\mathcal L=\AS_\Psi(cvw)\). Near \(v=\infty\), the translation \(w\mapsto w+y/v\) extends to the projective \(w\)-line. It fixes the boundary pointwise and tensors \(\mathcal L\) with \(\AS_\Psi(cy)\). Smooth base change carries this identity to \(Rj_*\mathcal L\): the pullback to the \(y\)-line of a boundary stalk, which is constant, is isomorphic to its tensor product with a nontrivial Artin--Schreier sheaf. Its cohomology therefore vanishes. Interchanging the variables gives the other boundary component. Thus \(j_!\mathcal L\to Rj_*\mathcal L\) is an isomorphism. For the nearby-cycle complex the composite of the two adjunction maps is this isomorphism, splitting off \(j_!\mathcal L\). Integration first in \(w\) gives \(\overline{\mathbf Q}_\ell(-1)[-2]\) supported at \(v=0\). Proper base change yields the asserted summand.
\end{proof}

\noindent\emph{Passage to iterated Fourier integrals.}
We specify how the splitting is used when several Fourier
kernels occur. Start with a lisse sheaf shifted by \([1]\)
on an open curve. Extension by zero across finitely many points,
finite direct image, pullback by a nonconstant map of smooth
curves, and tensoring by a lisse sheaf preserve perversity.
Indeed on a smooth curve the only ordinary cohomology sheaves
allowed are in degrees \(-1,0\), the former without sections
supported at points and the latter punctual. For pullback,
the injections from the stalks of the former into the geometric
generic stalk remain injections. For finite direct image use
proper base change and the separate branches over a strict
localization. Fourier transformation with kernel shift \([1]\)
is perverse exact by \cite[Theorem~1.3.2.3]{Laumon}.
Thus after \(a\) such kernels the generic stalk in degree
\(-1\) is the degree-\(a\) compact cohomology of the unshifted
integrand, by composition of direct images with compact support.
Here we count raw kernels, keeping any Tate twists separately.

At infinity the part of slopes \(>1\) comes only from the
infinity germ of the input. A finite point contributes slopes
\(<1\) before the linear translation factor, hence at most one
afterwards. A punctual term gives just that linear factor
up to constant induction. At the finite zero end of a transform
\(K\) the specialization sequence is
\[
 0\longrightarrow \mathcal H^{-1}(K)_0
 \longrightarrow \mathcal H^{-1}(K)_{\bar\eta}
 \longrightarrow R^{-1}\Phi_0(K)
 \longrightarrow \mathcal H^0(K)_0\longrightarrow0 .
\]
The two closed stalks have trivial inertia. The vanishing cycles
come only from the input at infinity, by local acyclicity of
the Fourier kernel on the finite line with the fixed input.
Thus the positive slopes here are exactly those of the local
\((\infty,0)\) transform. These assertions follow from
\cite[Propositions~2.3.2.1 and~2.3.3.1,
Theorem~2.4.3]{Laumon}. Projection to the indicated breaks
is exact and Weil equivariant. These rules apply at each step
before any further ramified pullback or tensor product.

\begin{lemma}[Arithmetic normalization of odd Fourier blocks]
\label{lem:even-rank-fourier-normalization}
Let \(n\in\{2,4\}\), and let \(r\) be odd with \(r>n\) or
\(r=n-1\). Let \(E/F\) be totally ramified of degree \(n\), with \(F=k((T))\),
and let \(\beta\in E\) have valuation \(-r\). Suppose that a
quasi-character \(\zeta\) of \(E^\times\) has ordinary differential
\(\beta\,dT/T\) on \(U_E^{(r+1)/2}\). Put
\(b=T\beta\) and \(\theta=\zeta\AS_\Psi(-\beta)\).
Induce \(\theta\) along the tame \(b\)-map and take its wild local
Fourier block at \(T=0\).
After removing its positive Fourier weight, normalize it by the
unramified sign \(-\delta\) for \(r>n\), and \(-1\) for \(r=n-1\),
where \(\delta\) is the Frobenius sign on the tame permutation set
of degree \(r-n\). The resulting rank-\(n\), Swan-\(r\) block
\(W\) satisfies
\[
 \det W=\zeta|_{F^\times},\qquad
 \eps(1/2,W,\psi_F)
  =\zeta(\beta)^{-1}\Psi\Res_E(\beta\,dT/T).
\]
The unnormalized construction commutes with extension of constants.
\end{lemma}
\begin{proof}
Since \(|r-n|\) is odd choose \(v\) with
\(b=\ell v^{n-r}\), \(\ell\in k^\times\).
Write \(t=T(v)=v^n A(v)\), \(A(0)\ne0\), so \(\beta=b/t\).
For \(v_E(y)\ge(r+1)/2\), the error in replacing
\(\beta\,d\log(1+y)\) by \(\beta\,dy\) has coefficient
of valuation at least \(2v_E(y)-r-1\ge0\).
Thus \(-\Res(\beta\,dy)=\Res(y\,d\beta)\) gives the ordinary
differential of \(\theta\) as
\(\beta\,dt/t+d\beta=\beta\,db/b\). Its order is \(-r-1\)
since \(n-r\) is odd, also when \(dt=0\).
The induction here is along the separable tame \(b\)-map.
Set
\(u=\zeta(t)\), \(e=\zeta(\beta)^{-1}\Psi\Res(\beta\,dt/t)\).
First take \(\zeta\) of finite order and compute in
\(\mathbf C^\times/\mathbf R_{>0}\).
On the \(v\)-torus take the finite-unit realization of \(\theta\)
with its tame and unramified factors, tame at \(v=\infty\).
Push along \(b\) and extend by zero at zero to obtain \(\mathcal R\).
These operations and Fourier transformation commute with
extension of constants.

For \(r>n\) put \(d=r-n\). At \(b=\infty\) the input has
rank \(d\) and slope \(r/d>1\). Thus twisting by \(\AS(bX)\)
leaves Swan \(r\) for all finite \(X\), and the shifted
Fourier sheaf is lisse of rank \(r\) there
\cite[Theorem~2.1.1(ii) and Corollary~2.1.2]{LaumonSemi}.
At \(T=1/X=0\) stationary phase gives a wild block
\(\widetilde W\) of rank \(n\) and Swan \(r\), and a tame block
\(K_D\) from the rank-\(d\) germ \(D\) at \(b=0\).

The induction constant for a totally tamely ramified odd extension
and the differential \(db\), of order \(-2\) at infinity, is one.
Indeed for the logarithmic differential it is the permutation sign:
inverse tame character orbits pair by the Gauss identity. A nontrivial
self-dual orbit has even size \(2c\), its character is trivial on
\(k_c^\times\), and its Gauss sum is \(q^c\). This follows by
partitioning into trace fibres: the zero fibre is \(k_c\), all
nonzero fibres have the same character sum, and the total sum is zero.
The remaining constant-extension sign is \((-1)^{2c-1}\).
Scaling the logarithmic differential by \(b\) cancels this permutation
sign; its determinant is unramified. The same assertion for constant
extensions follows from the even order of \(db\), and transitivity
gives the general case. The centred Tate formula therefore gives
\(B:=\eps_0(\mathcal R_\infty,db)=u\): its character argument is
\(b/\beta=t\), and the remaining additive residue is
\(\Res d\beta=0\).

Put \(a_D=\det D(T)\), \(\kappa_D=\eps_0(D,dT)\), and let
\(\Gamma_D\) be the product of the orbit Gauss multipliers in
the tame Fourier block. On an orbit of length \(c\), with inducing
uniformizer value \(\alpha\), the determinant is
\((-1)^{c-1}\alpha\), the finite Tate factor is \(\alpha G_c\),
and the Fourier multiplier is \(-G_c\), including trivial tame
inertia with the zero-extension convention. Hence
\(\Gamma_D/\kappa_D=(-1)^d/a_D\).
Fourier inversion gives
\(R\Gamma_c(\mathbf A_X^1,\widehat{\mathcal R})=0\).
Writing \(\widetilde u=\det\widetilde W(T)\) and
\(\widetilde e=\eps(\widetilde W,dT/T)\), its local-factor identity
and its determinant at the zero stalk give
\[
 (\widetilde e/\widetilde u)\kappa_Da_D^{-2}\Gamma_D^{-1}=1,
 \qquad
 \widetilde u a_D\Gamma_D=(-1)^r\kappa_DB.
\]
Indeed reciprocity for \(X\) identifies the determinant at
infinity with that on \(H_c^1(\mathbf G_m,\mathcal R)\) of
odd rank \(r\). Hence
\(\widetilde u=(-1)^{r-d}B=u,\ \widetilde e=(-1)^da_Du\).
Reciprocity on the \(v\)-torus identifies the character at
\(w=1/v=0\). Its uniformizer value is \(\theta(v)\), and its
constant-unit character is \(\zeta^{-1}|_{k^\times}\). Thus
\[
 a_D=\delta\zeta(\ell)^{-1}
       [\zeta(v)\Psi\Res(\beta\,dv/v)]^d.
\]
In \(a_Du/e\), the multiplicative argument is
\(v^dt\beta/\ell=1\), and the additive residue is
\(\Res(\beta\,d\log\beta)=0\). Hence
\(a_Du/e=\delta\). Twisting the wild block by the unramified
sign \(-\delta\) gives a block \(W\) with
\(\det W(T)=u\) and \(\eps(W,dT/T)=e\).

For \(x\) in any constant extension, replace \(\theta\) by
\(\theta\AS(xb)\) to compute the determinant at \(X=x\).
The centre is \(\beta(1+xt)\). The ratio to the zero stalk
is \(\zeta(1+xt)^{-1}\), since
\[
 \Res\bigl(
 \beta\,d\log(1+xt)+xb\,d\log(t/(1+xt))+xb\,db/b\bigr)
 =\Res(x\,db)=0.
\]
Reciprocity for \((X-x)/X\) therefore gives
\(\det W(1+xT)=\zeta(1+xt)\); the tame block has trivial
principal-unit determinant. Norms of linear units from constant
extensions generate a dense subgroup of the principal units.
On constant units the determinant of the Fourier sheaf is trivial
by reciprocity, and removing the tame block gives
\((\det W)|_{k^\times}=\zeta|_{k^\times}\). Thus
\(\det W=\zeta|_{F^\times}\).

For \(r=n-1\), the tame map is \(b=\ell v\), and the Fourier
transform has a single wild block of rank \(n\) and Swan \(r\) at
infinity. Put \(a_D=\theta(b)\) and
\(\eta=\zeta^{-1}|_{k^\times}\). The tame germ at infinity of
the input has uniformizer value \(a_D\) and unit character \(\eta\).
The centred Tate calculation gives \(B=u\) and \(a_De=u\).
Let \(g=G(\eta)\), \(h=G(\eta^{-1})\) be the Gauss phases;
then \(gh=1\), including \(G(1)=-1\).
The zero stalk of the Fourier sheaf is the rank-\(r\) space
\(U=H_c^1(\mathbf G_m,\mathcal R)\), with
\(\det(\Fr|U)=-uh/a_D\).
Its local generic class at zero is \(U+L\), where \(L\) has
inertia character \(\eta\) and uniformizer phase \(-a_Dg\).
To check this also for \(\eta=1\), the nearby-minus-special class
is determined by the tame germ at \(b=\infty\): a pure Kummer
sheaf has generic shifted Fourier phase \(-a_Dg\); for trivial
inertia its generic phase is \(a_D\), and the special class is
\(\unr(a_D)-\unr(qa_D)\) before
removal of positive weights. Their difference has phase
\(a_D=-a_DG(1)\). The formula also permits a unipotent extension.

The closed stalk cancels the zero-extension factor of \(U\), while
\(\eps_0(L,dX)=-a_D\). Fourier inversion then gives
\(\eps_0(\widetilde W,dX)=(-a_D)^{-1}\) and
\(\det\widetilde W(T)=u\). On constant units the determinant
is \(\eta^{-1}\); its principal-unit part is trivial because its
slope is less than one, as is \(\zeta|_{U_F^1}\).
Changing \(dX\) to \(dT/T\) gives
\(\eps(\widetilde W,dT/T)=-u/a_D=-e\).
Thus the required unramified normalization is \(-1\).

For the absolute values put \(q=|k|\). In \eqref{eq:loc-rules}
the unitary modulus \(q^{a(V)/2}\) gains \(q^{-2\dim V}\)
at the double pole of \(db\). For \(r>n\) the tame Gauss
moduli cancel orbit by orbit, so \eqref{eq:loc-line} gives
\(|\det\widetilde W(T)|=q^d q^{(r-3d)/2}|\kappa_D/\Gamma_D|=q^{n/2}\).
For \(r=n-1\), put \(i=\dim\eta^I\). Then
\(|\det(\Fr\mid U)|=q^{1+(r+1)/2+(1-i)/2-2}=q^{(r-i)/2}\).
The nearby line supplies \(q^{(1+i)/2}\) by the Gauss sum or
the Tate twist, again giving \(q^{n/2}\).
The slope \(r/n\) forces irreducibility by Swan integrality.
An open normal subgroup of inertia acting unipotently thus
fixes the block. A Frobenius power centralizing the finite
inertia image is scalar, so scaling by \(q^{-1/2}\) gives a
unitary block. An unramified
twist of \(\zeta\) of value \(c\) on \(v\) tensors the transform
by that constant line. It multiplies the determinant at \(T\)
and the logarithmic root number by \(c^n,c^r\), as required
at \(t,\beta^{-1}\), since \(a(W)-n=r\).
\end{proof}

\begin{lemma}[The minimal quadratic Fourier parameter]
\label{lem:quadratic-fourier-normalization}
For a scalar-minimal ramified quadratic supercuspidal \(\tau\) of
odd Swan conductor \(r\), with type field \(E\), coefficient \(\beta\)
and field character \(\zeta\), the normalized block in
Lemma~\ref{lem:even-rank-fourier-normalization} is
\(\rec_{2,F}(\tau)\).
For \(\Sw(\chi)<r/2\), twisting the type by \(\chi\circ\det\)
twists this normalized block by \(\chi\).
\end{lemma}
\begin{proof}
Put \(a=(r+1)/2\), and denote the normalized block by \(W\).
Choose \(t=T(v)=v^2A(v)\) and \(b=\ell v^{2-r}\) as in the
preceding proof. Its determinant and standard epsilon factor are
already known. We identify its scalar twists and then apply bounded
rank-two converse.

For \(\Sw(\chi)=m<r/2\), the twisted type has coefficient
\(\beta' =\beta+C\) and field label
\(\zeta' =\zeta(\chi\circ N_{E/F})\), by
Lemma~\ref{lem:quadratic-low-scalar-gj}. Its Fourier inducing
character is
\(\theta'=\theta(\chi\circ N_{E/F})\AS(-C)\).
We verify the covariance of the unnormalized blocks directly.

For a finite-unit character of Swan \(d\) in a coordinate \(z\),
write its ordinary coefficient as
\(c(z)=\sum_{\lfloor d/2\rfloor<i\le d}c_i z^{-i}\).
Replace \(z_0^{-1}\) by \(z_0^{-1}(1+y)\), where
\(v(z_0)=l>0\) and \(v(y)>ld/2\). Dividing by the central value
and \(\AS(c(z_0)y)\) leaves a lisse sheaf with
trivial special fibre. Indeed, modulo \(S^{d+1}\), the quotient of
the two linear units is
\(1+y\sum_{i=1}^dS^iz_0^{-i}\). Divide out its truncation through
degree \(\lfloor d/2\rfloor\); the remaining ordinary corrections
at degree \(i\) have valuation at least \(2v(y)-li>0\).
Every inverted denominator specializes to a unit on this affine
chart. Tame characters have trivial variation on the special fibre.

On the two-kernel chart put
\(b'(v)=b(v)+T(v)C(T(v))\). The leading term is unchanged, so
the two maps have the same tame degree \(d=|r-2|\).
The two Fourier transforms compute the degree-two compact cohomology of
\[
 \Theta(u)\mathcal X(X)
       \AS_\Psi((b(u)-b'(v))X),
\]
where \(\Theta\) realizes \(\theta\) and \(\mathcal X\) realizes
\(\chi\). At \(u=v,\ X=1/T(v)\) the kernel argument is
\(-C\) and \(\mathcal X\) gives \(\chi\circ N_{E/F}\).
For the separable part this is reciprocity. For a purely
inseparable step \(E/E_0\) of degree \(2^i\) the norm is
\(x\mapsto x^{2^i}\), an isomorphism onto \(E_0=E^{2^i}\)
since the residue field is perfect. On algebraic closures
this power map commutes with Galois action, so the identification
of Weil groups by restriction is the one induced by this
isomorphism, with the same Frobenius degree. This proves the
norm assertion also in this case. The central line is therefore
\(\theta'\). Write
\[
 u=v(1+v^Hx),\qquad X=T(v)^{-1}(1+v^Jy),\qquad
 H=r/2+1/4,\quad J=r/2-1/4.
\]
After the purely inseparable change adjoining a fourth root of
\(v\), these are integral charts with unchanged Weil group and
Frobenius. We have \(H+J=r\), \(2H>r\), and \(J>m\).
The two ordinary variations cancel the linear kernel terms;
the mixed term is \(\AS_\Psi(cxy)\),
\(c=\overline{v^r\beta}\ne0\), and all higher terms have positive
valuation. Lemma~\ref{rev-odd-chart} supplies its single arithmetic
Tate line. Its Tate twist cancels the twist in Fourier inversion.
The radicial change leaves the split map Weil equivariant over
\(k((v))\). Frobenius reciprocity now gives a nonzero map
from the induction of \(\theta'\) along the tame map
\(b'(v)\) to the inverse transform. Indeed the pole or zero
of \(b'\) has odd order \(d\), and
\(\beta'\,db'/b'\) shows that the inducing line still has Swan
\(r\). Its induced slope is \(r/d\).

For \(r>2\), the inverse wild block has rank \(r-2\) and slope
\(r/(r-2)\). The other, initially tame block has after twisting
inverse slope \(m/(m-1)>r/(r-2)\) if \(m>1\), and contributes
no slope greater than one if \(m\le1\). Finite \(X\)-points
contribute only slopes at most one. The nonzero map from the
induced central line to the isolated block is an isomorphism:
both have rank \(r-2\), and Swan integrality with
\(\gcd(r,r-2)=1\) forces the image to have that rank.
For \(r=1\), only tame \(\chi\) occur; the inverse
\((\infty,0)\) block has rank one and Swan one, and finite
\(X\)-points give no wild cycles there. Thus the same map is again
an isomorphism. The normalizing sign is unchanged, since the tame
degree and its leading residue are unchanged. We obtain
\(W(\zeta',\beta')=W(\zeta,\beta)\otimes\chi\), with the
complete arithmetic normalization.

The standard epsilon computation above for the twisted data and
Lemma~\ref{lem:quadratic-low-scalar-gj} now identify the scalar
epsilon factors for every \(m<r/2\). The block \(W\) is
irreducible: its single slope is \(r/2\), in lowest terms, and
Swan integrality forces a nonzero subrepresentation to have rank two.
Its inverse under the known rank-two correspondence has conductor
\(r+2=2a+1\) and central character \(\zeta|_{F^\times}\).
This central character is trivial on \(U_F^a\): in the ordinary
type law \(v_F(\Tr_{E/F}\beta)\ge1-a\).
The characters with conductor exponent at most \(a\) have
\(m\le a-1<r/2\). Lemma~\ref{rev-odd-bounded-converse} therefore
identifies this representation with \(\tau\), proving the assertion.
\end{proof}

\begin{lemma}[Tame pullback of the field character]
\label{rev-odd-pullback-sign}
Let \(W\) be the normalized odd Fourier block of rank \(n=2\) or \(4\), of odd Swan \(s>n\), with type field \(E\), ordinary coefficient \(\beta\), and field character \(\zeta\). Let \(F'/F\) be totally tamely ramified of odd degree \(m\). Then the type data for \(W|_{W_{F'}}\) on \(E'=EF'\) have coefficient \(\beta\) and character \(\zeta\circ N_{E'/E}\) times an unramified sign. Relative to the normalizations of Lemma~\ref{lem:even-rank-fourier-normalization}, that sign at a uniformizer is
\[
 \Psi\bigl((n/2)((m-1)/2)\bigr)\ \delta_{ms-n,k}/\delta_{s-n,k},
 \qquad \delta_{j,k}=(-1)^{[k:\mathbb F_2](j^2-1)/8}.
\]
Here the displayed additive sign uses the absolute-trace character.
\end{lemma}
\begin{proof}
We use the tame coordinate \(T=A z^m\), \(A\in k^\times\), write \(d=s-n\), \(b=\ell u^{-d}\), \(T=t(u)\) and \(\beta=b/t(u)\). Coprimality gives \([E':E]=m\) and \([E':F']=n\). In \(E'\) choose a uniformizer \(v\) with \(u=a v^m\), \(a\in k^\times\), by extracting the odd root of a principal unit. Write \(Az_0^m=t(u)\). The transformed frequency \(b'=z_0\beta\) has odd pole \(ms-n\).

We use the inverse Fourier chart at \(b'(t_*)\), where \(t_*\) denotes the parameter corresponding to \(v\) at the centre. In the original integration variable put
\[
 u^{-1}=(a t_*^m)^{-1}(1+t_*^{ms/2}y),\qquad
 X=z_0(t_*)^{-1}(1+t_*^{ms/2}w).
\]
After the purely inseparable extension clearing the half exponent
this is an affine automorphism in the generic coordinates
\(u^{-1},X\). The excluded torus points are still extended by
zero and do not meet the affine special plane. The phase is the character \(\theta(u)\) of the first Fourier input times
\(\AS_\Psi(b(u)X^m/A-b'(t_*)X)\). The two kernel arguments agree at the centre.

At the exact half radius the finite-unit computation in the proof of
Lemma~\ref{lem:quadratic-fourier-normalization} acquires one additional term. For \(u^{-1}\mapsto u^{-1}(1+p)\), the linear-unit quotient is \(1+p\sum_{i=1}^{s}S^i u^{-i}\). Divide out its truncation through \(\lfloor s/2\rfloor\), which specializes to the identity because \(s\) is odd. Only high--low pairs of total degree \(s\) survive in the quadratic error. Their number is \(\lfloor s/2\rfloor\), and every term of order three or higher has positive valuation. Thus the additional special-fibre term is
\(\lfloor s/2\rfloor\,\overline{c_s p^2/u^s}\), where \(c_s\) denotes the leading ordinary coefficient of \(\theta\).

With \(C=\overline{t_*^{ms}\beta}\ne0\), the special plane carries the sheaf
\[
 \AS_\Psi\bigl(C[yw+(n/2)y^2+((m-1)/2)w^2]\bigr).
\]
The \(y^2\) coefficient before reduction is
\(\lfloor s/2\rfloor+\binom d2\equiv n/2\pmod2\),
since \(b(u)/b(a t_*^m)=(1+t_*^{ms/2}y)^d\).
The \(w^2\) coefficient is \(\binom m2\) and the mixed coefficient is one. Under the absolute-trace character each square term is an arithmetic Artin--Schreier coboundary away from its associated linear term. After translating \(y,w\) by constants, Lemma~\ref{rev-odd-chart} splits off a Tate line. The translation leaves the constant \((n/2)((m-1)/2)\), as is also seen by summing first in \(w\), so the sign is independent of \(C\) and \(A\).

The tame summand of the first transform stays tame. At the inverse frequency the wild summand has slope \(ms/(ms-n)>1\), excluding contributions from finite points. The nonzero map from the induced central character has rank \(ms-n\), by integrality of the Swan and \(\gcd(ms,ms-n)=1\). Fourier inversion removes the Tate line. The character at the centre is \(\theta\circ N_{E'/E}\); multiplication by the Artin--Schreier character of \(\beta\) recovers \(\zeta\circ N_{E'/E}\). For the ordinary differential take increments of valuation
at least \((ms+1)/2\). Their trace has valuation at least
\((s+1)/2\) downstairs and each higher elementary symmetric
term has valuation at least \(s+1\). Trace--residue compatibility
and \(dt/t=dz_0/z_0\) give the asserted pullback.
The arithmetic sign from the special plane and the ratio of the
two normalizing signs in Lemma~\ref{lem:even-rank-fourier-normalization}
give the stated uniformizer value. In fact it is \(\delta_{m,k}\).
For odd \(j\), replacing \(j\) by \(j+4a\) changes
\((j^2-1)/8\) by \(a\) modulo two. Apply this with
\(j=m(s-n)\), \(4a=n(m-1)\). The change cancels the translated
plane sign, and \(\delta_{j,k}\) is multiplicative in odd \(j\). 
\end{proof}

\begin{lemma}[The stationary Witt line]\label{lem:stationary-witt-line}
Let \(k\) have order \(q=2^f\), let
\(\Psi(t)=(-1)^{\Tr_{k/\mathbf F_2}(\alpha_\Psi t)}\)
be nontrivial and let \(Q(t)=\chi^{-1}(1+tT^n)\), \(n\ge1\).
Assume \(\chi\) is trivial on \(U_F^{3n}\) and
\(\chi(1+tT^{2n})=\Psi(ct)\), \(c\ne0\).
We use norm pullback over residue extensions. Then the corresponding
line \(\mathcal Q\) has just one compact cohomology group, a
line in degree one. Write \(G=q^{-1/2}\sum_{t\in k}Q(t)\).
For \(\delta=\pm1\) the eigenvalue on
\(H_c^1(\mathbf A^1_{\bar k},\mathcal Q^\delta)\) is
\(-\sqrt q\,G^\delta\), and \(G^4=(-1)^f\).
\end{lemma}
\begin{proof}
We first justify passage from the finite-unit traces to
arithmetic isomorphisms in affine families.
Two lisse lines of finite two-power order on \(\mathbb A^a_k\)
with equal pointwise traces over every finite extension of \(k\) are
isomorphic. Otherwise a power of their quotient has order two
and every closed-point Frobenius acts on it by one.
By the Artin--Schreier sequence and affineness it is given by
a polynomial \(P\) modulo \(H^2-H\). Reduce each nonconstant
monomial until some exponent is odd. The constant term is removable
by the trace condition at zero.

Over \(\mathbb F_{2^N}\supset k\) the polynomial
\(\sum_{i=0}^{N-1}P^{2^i}\) vanishes on the torus.
For large \(N\) the exponent vectors in this sum are distinct
modulo \(2^N-1\). Indeed a collision would give
\(2^j v\equiv w\) for two reduced vectors, with
\(0\le j\le N/2\) after interchanging them. All entries on both
sides are then smaller than \(2^N-1\), so \(j=0\) by parity
and \(v=w\). Independence of the monomials on the torus now
forces \(P=0\), a contradiction.

In particular we can evaluate an inverse character on polynomial
families of principal units modulo \(T^r\). On the group of such
units the Lang map \(g\mapsto\Fr_q(g)/g\), with \(\Fr_q\) raising
coefficients to the \(q\)-th power, is finite étale by successive
solution of equations \(X^q-X=a\) in the digits. Its kernel is the
group of rational units. Over a point \(u\) defined over \(k_d\),
iteration shows that geometric Frobenius translates a lift by
\(\prod_{i=0}^{d-1}\Fr_q^i(u)^{-1}\). Applying the given character
to this translation gives exactly the inverse norm-pullback value.
The resulting line is multiplicative by multiplication of lifts.

Modulo \(T^{3n}\) the map
\((t,u)\mapsto1+tT^n+uT^{2n}\) carries Witt addition to
multiplication. Thus norm on these units is Witt trace.
The multiplicative character sheaf on this group, restricted to
\((t,0)\), gives \(\mathcal Q\). Thus on the plane with coordinates
\(x,z\) the product of the lines at \(x\) and \(x+z\) is
\[
 \mathcal Q(z)\otimes\AS_\Psi(c x^2+c xz).
\]
Indeed the Witt cross term gives \(cxz\), and the square at \(x\)
gives \(cx^2\). These identities respect Frobenius and the
rigidification at zero. Write \(a^2=\alpha_\Psi c\). Under the
absolute-trace character the exponent \(a^2x^2\) differs from \(ax\)
by an Artin--Schreier coboundary. Integrating in \(x\) therefore
gives the Tate line in degree two at \(z=a^{-1}\) and zero elsewhere.
By the change of variables and K\"unneth,
\[
 R\Gamma_c(\mathbf A^1_{\bar k},\mathcal Q)^{\otimes2}
   \simeq \mathcal Q_{a^{-1}}(-1)[-2].
\]
Hence the cohomology is one line in degree one. Its eigenvalue
is \(-\sqrt q\,G\) by the trace formula, so \(G^2=Q(a^{-1})\)
and \(G^4=\Psi(c/a^2)=(-1)^f\). For the inverse line the same
argument applies and the sum is conjugated, giving \(G^{-1}\).
\end{proof}

\begin{lemma}[Fourier transform of a scalar character of even Swan conductor]
\label{lem:even-scalar-fourier-input}
We use the absolute-trace residue character. Let \(\chi\) have Swan
conductor \(2n>0\), with \(\chi(T)=1\) and
\(\chi|_{k^\times}=1\). Let
\(C(z)=\sum_{j=n+1}^{2n}c_jz^{-j}\) be its canonical ordinary
coefficient, and put
\[
 b=zC(z),\quad
 Q(y)=\chi^{-1}(1+yT^n),\quad G=q^{-1/2}\sum_{y\in k}Q(y).
\]
The arithmetic local Fourier transform \(H_\chi\), with shift \([1]\),
is
\[
 H_\chi=\Ind_{W_{k((z))}}^{W_{k((b^{-1}))}}
 \left(\unr_{k((z))}(-\sqrt q\,G^{(-1)^{n-1}})
       \chi_z\AS_\Psi(C(z))\right).
\]
Here \(b=zC(z)\) defines the tame extension of degree \(2n-1\),
and \(\chi_z\) is \(\chi\) in the coordinate \(z\).
Moreover \(|G|=1\) and \(G^4=(-1)^{[k:\mathbb F_2]}\).
\end{lemma}
\begin{proof}
Use the inverse-character line on principal units modulo
\(T^{2n+1}\) from Lemma~\ref{lem:stationary-witt-line}.
Its pullback by \(X\mapsto1+TX\) is the lisse extension of
\(\mathcal A_\chi\) across zero. Indeed the tame and constant
factors are trivial, the wild line has trace one at zero,
and Lemma~\ref{lem:rank-one-extension-traces} gives the same
traces over every residue extension. Both lines have finite
two-power order. In particular evaluation at \(X=z^{-1}\)
gives the arithmetic character \(\chi_z\), including its
uniformizer value.

Modulo \(T^{2n+1}\), put
\[
 P_X=\sum_{j=1}^nX^{j-1}T^j,\qquad
 R_X=\sum_{j=n+1}^{2n}X^{j-1}T^j.
\]
Under \(X\mapsto X+w\), the unit ratio is
\((1+wP_X)(1+wR_X/(1+wP_X))\). On the group \(1+U\)
with \(U\in T^{n+1}k[T]/(T^{2n+1})\) the line is
\(\AS_\Psi([T^0](C(T)U))\), where \([T^0]\) extracts the
constant coefficient. Indeed norm is coefficientwise trace
there and inversion leaves this additive character unchanged.
Thus we can use the ordinary law on the second factor as an
identity of sheaves before specializing \(X,w\).
At \(X=z^{-1}\), its linear pairing cancels the Fourier term
\(bw\). Its quadratic coefficient at \(c_jX^{j-2}w^2\) is
\(j-n-1\), by counting products in \(R_XP_X\).
With \(w=z^{n-1}t\), only \(j=2n\) survives. Terms of degree
\(i\ge3\) in \(w\) have \(X\)-degree at most \(2n-i\), hence
positive \(z\)-valuation at least \((i-2)n\).
The low unit specializes to \(1+tT^n\), so the special fibre is
\(Q(t)\Psi((n-1)c_{2n}t^2)=Q(t)^{(-1)^{n-1}}\).
This also covers \(n=1\), when the extra quadratic term is absent.

Strip off the central line \(\chi_z\AS_\Psi(C(z))\),
since \(bX=C(z)\). After the linear cancellation the low
factor has coefficients \(z^{n-j}t\) for \(1\le j\le n\),
and the remaining high phase is integral as above. Thus the
quotient extends lisse on the affine line over \(k[[z]]\).
Write \(\mathcal S\) for its special fibre and \(j\) for the
affine inclusion in the projective line. For nearby cycles
\(\mathcal R\) of the generic extension by zero, smooth base
change gives \(j^*\mathcal R=\mathcal S\) on the special fibre.
The adjunction maps
\[
 j_!\mathcal S\longrightarrow\mathcal R
         \longrightarrow Rj_*\mathcal S
\]
compose to an isomorphism. Indeed \(\mathcal S^2\) is the
Artin--Schreier line of \(c_{2n}t^2\), equivalent to that of
\(\sqrt{c_{2n}}t\). Thus wild inertia at infinity has no
invariants on \(\mathcal S\), and its higher cohomology
vanishes since \(\ell\ne2\). This kills the entire boundary
stalk of \(Rj_*\mathcal S\). Proper base change therefore
splits off \(H_c^1(\mathcal S)\) equivariantly for the Weil
group. By Lemma~\ref{lem:stationary-witt-line} its Frobenius is
\(-\sqrt q\,G^{(-1)^{n-1}}\). Restoring the central line
gives the stated inducing character. The affine input is lisse,
so stationary phase identifies the generic Fourier cohomology
at infinity with the local transform. The nonzero induced map
given by Frobenius reciprocity is an isomorphism since both
ranks are \(2n-1\) and the target is irreducible on inertia.
\end{proof}

\begin{lemma}[Fourier transport by an even scalar]
\label{lem:even-scalar-fourier-transport}
Let \(W\) be a normalized odd Fourier block of rank \(n\in\{2,4\}\)
and odd Swan conductor \(s_*>n\), as in
Lemma~\ref{lem:even-rank-fourier-normalization}, and write
\(\nu=-\delta_{s_*-n}\) for its raw normalization sign.
Let \(\chi\) have even Swan conductor \(h>s_*/n\), trivial tame
part and \(\chi(T)=1\). Write its wild Fourier transform as
\(\Ind_{K/B}(g_\chi\eta)\), as in
Lemma~\ref{lem:even-scalar-fourier-input}.
There is a normalized odd Fourier block \(W'\) over \(K\),
of rank \(n\) and Swan conductor \(s_*\), such that the wild
Fourier transform of \(\nu W\chi\) is
\[
 \Ind_{K/B}(g_\chi\eta\otimes\nu W').
\]
For a tame block \(K_0\), the corresponding transform is
\(\Ind_{K/B}(g_\chi\eta\otimes K_0(z))\),
where \(z\) is the physical parameter of \(K\).
\end{lemma}
\begin{proof}
It suffices to use the absolute-trace residue character
\(\Psi_1\). Indeed if \(\Psi(x)=\Psi_1(ax)\), pass to
\(\Psi_1\) by multiplying both the old and the new Fourier
frequencies by \(a\). This multiplies \(\beta,C\) and the
transformed coefficient by \(a\), preserving the physical
parameters and every Artin--Schreier line. The scalar Gauss
sum in Lemma~\ref{lem:even-scalar-fourier-input} uses only
\(\chi\). The logarithmic derivative of the frequency and the
field maps defined by equality of frequencies are unchanged.
This is a change of variables over \(k\), including the
arithmetic action.
Put \(E=k((u))\), \(t=T(u)\), \(b_0=t\beta\), and
\(\theta=\zeta\AS(-\beta)\), where
\(\zeta\) is the full field label of the input. We use its finite-unit
sheaf \(\Theta\), its induced sheaf \(\mathcal R\) on the
\(b\)-line, and its Fourier transform \(\widehat{\mathcal R}\),
as in the proof of Lemma~\ref{lem:even-rank-fourier-normalization}.
Take
\[
 C(z)=\sum_{h/2<j\le h}c_jz^{-j},\qquad
 B(z)=zC(z),\qquad \mathcal D(z)=zB'(z)/B(z),
 \qquad \eta=\chi_z\AS(C(z)).
\]
Thus \(K=k((z))\) lies over \(B=k((b^{-1}))\) by \(b=B(z)\),
a tame map of degree \(L=h-1\). The ordinary differential of
\(\eta\) is \(dB(z)/z\). By
Lemma~\ref{lem:even-scalar-fourier-input} the unramified
factor \(g_\chi\) has Frobenius value
\(-\sqrt q\,G^{(-1)^{h/2-1}}\). For the norm pullback to
constants of degree \(f\), the middle sum is
\(G_f=(-1)^{f-1}G^f\), by taking the \(f\)-th power of
Frobenius on the degree-one line in
Lemma~\ref{lem:stationary-witt-line}. Thus the full value
of \(g_\chi\) takes its \(f\)-th power in either parity.

Write \(t,b_0,\beta,\zeta,\theta\) for the input data and put
\(\delta=nh-s_*>0\). There is a unique \(t'\) near \(t\) with
\(B(t')=B(t)+b_0\) and \(t'/t\in U_E^\delta\), by tame inversion.
Set
\begin{equation}\label{rev-odd-eq-20-1}
 \beta'=\mathcal D(t')B(t')(1/t+1/t'),\quad b_0'=t'\beta',
 \qquad \zeta'=\theta\,\eta(t)/\eta(t').
\end{equation}
In this display \(\eta(t)\) means the norm pullback through the
indicated degree-\(n\) parameter map. The new type field embeds its
base parameter by \(z=t'\), and \(b_0'\) has the same leading term as
\(b_0\): first-order tame inversion gives
\((1/t+1/t')\,(dB/d(1/t'))=b_0(1+O(\pp_E))\).
Thus \(b_0'\) still has odd pole \(s_*-n\) and \(t'\) still has
degree \(n\).

The label in \eqref{rev-odd-eq-20-1} is ordinary with coefficient \(\beta'\).
For \(J=(s_*+1)/2\), use the basis \(1,u,\ldots,u^{n-1}\) in both
field maps. The linear coefficient transport
\(\sum u^i a_i(t)\mapsto\sum u^i a_i(t')\) differs from the identity
by an operator raising the type chain by \(\delta\): substitute
\(t'=t(1+O(\pp_E^\delta))\) termwise, including negative
Laurent powers. Its inverse has the same bound. For fixed
\(y\in\pp_E^J\) the two multiplication matrices differ by
an operator raising the chain by \(J+\delta\). Indeed compare
\(P(yx)\) with \(yP(x)\) for the displayed transport \(P\).
Consequently the ratio of \(\det(1+M_y)\) for the two field maps
is \(1+\Tr_{t}y-\Tr_{t'}y\) modulo
\(T^{h+1}\): every nonlinear difference has chain degree at least
\(2J+\delta>nh\), and the trace difference has valuation at least
\(\lceil(J+\delta)/n\rceil>h/2\). We apply the ordinary character
of \(\eta\) to this ratio and use trace--residue compatibility. Its
differential is \(dB(t)/t+dB(t')/t'\); the differential \(db_0/t\)
of \(\theta\) adds to give
\((1/t+1/t')dB(t')=\beta'\,dt'/t'\).
This works for inseparable original fields as well. Hence the inverse
label \(\theta'=\zeta'{\rm AS}(-\beta')\) has logarithmic ordinary
coefficient \(\beta'\) for \(db_0'/b_0'\), and Swan exactly \(s_*\).

The local transform of \(\nu W\chi\) at \(b=\infty\) has the form
\begin{equation}\label{rev-odd-eq-20-2}
 {\rm Ind}_{K/B}(g_\chi\eta\cdot\nu W'),
\end{equation}
where \(W'\) is the normalized odd block of \eqref{rev-odd-eq-20-1}, with original
\(\nu=-\delta_{s_*-n}\). The transform of the auxiliary tame block
\(K_i\chi\) is \({\rm Ind}_{K/B}(g_\chi\eta\cdot K_i(z))\);
the tame representation here is in the physical \(z\)-coordinate.
For the assertion about the physical \(z\)-coordinate, extend the
tame factor on the punctured line by its tame monodromy, with
physical coordinate \(1/X\). On the chart of
Lemma~\ref{lem:even-scalar-fourier-input} this coordinate is
\(z/(1+z^{h/2}t)\). The principal unit has compatible prime-to-two
roots reducing to one by Hensel's lemma. Thus the tame factor on
the chart is canonically its value at \(z\), including Frobenius.
The clean affine summand and adjunction in that proof give a
natural map from the asserted induction to the wild transform.
After extending constants, each simple tame constituent is a sum
of characters. For each character the map is nonzero by the
splitting, and is an isomorphism by the same slope and rank
argument as there. The possible contribution from the finite
point \(X=0\) is tame. Both functors are exact, so the map is
an isomorphism also on extensions of the constituents.

For the wild assertion, transform
\(\widehat{\mathcal R}\mathcal X\) in the physical variable
(\(\mathcal X\) is the scalar sheaf lisse on the affine line).
By Fourier integration the kernel over \(u,b\) is
\(\Theta(u)\widehat{\mathcal X}(b+b_0(u))\), with one cohomological
shift. Pull back in \(b\) by \(B(z_0)\), divide by \(\eta(z_0)\), and
Fourier-transform in \(1/z_0\). At \(u=t_*, z_0=t'(t_*)\) choose
the branch \(B(z_1)=B(z_0)+b_0(u)\) with \(z_1/z_0\) near one;
there \(z_1=t(t_*)\). The affine integrand from that branch at
\(b_0'=b_0'(t_*)\) is
\[
  g_\chi\,\Theta(u)\,\frac{\eta(z_1)}{\eta(z_0)}
                         {\rm AS}(-b'_0(t_*)/z_0).
\]
We justify the use of Lemma~\ref{lem:even-scalar-fourier-input}
on the chart. Both sides of that identity are already defined
over the fraction field \(B^{\rm h}\) of the henselian local
ring at infinity. On one side use the Fourier sheaf of
\(\mathcal X\), lisse near the generic point, and on the other
the finite map \(b=B(z)\) with the finite-unit and
Artin--Schreier lines defining \(\eta\) and the constant
Weil factor \(g_\chi\). There is a single point over infinity,
totally ramified of degree \(L\). The isomorphism after completion
is equivariant over \(B^{\rm h}\) itself. Indeed a separable
algebraic element of the completion over \(B^{\rm h}\) belongs
to \(B^{\rm h}\), by approximating it there and applying Hensel's
lemma closer than the distances to the other roots. Thus every
finite Galois extension is linearly disjoint from the completion.
The map of absolute Galois groups is surjective, hence so is
the map on Weil groups since the residue field is unchanged.

In the coordinates below use \(b_0(u)=\kappa u^{n-s_*}\),
\(\kappa\in k^\times\), as in
Lemma~\ref{lem:even-rank-fourier-normalization}. The terms
\(B(z_0)\) and \(b_0(u)\) have pole orders \(nL\) and
\(s_*-n=nL-\delta\) in the \(t_*\)-valuation, with constant
nonzero leading coefficients. Hence \((B(z_0)+b_0(u))^{-1}\)
is a positive power of the parameter times a unit on the
henselization along the affine special plane. This defines
a map to the henselian trait, taking the generic part into
its puncture. Clearing denominators in the equation for
\(z_1/z_0\) gives the reduction \((z_1/z_0)^L=1\).
The simple root one lifts over the entire henselian chart
and splits off one sheet there. The splitting passes to
nearby cycles. Indeed after separating constant factors one
may work with finite coefficients, when the maps and the
projector identity descend to an étale neighbourhood of the
special plane by finite presentation. Nearby cycles are étale
local there and the splittings are compatible under reduction.
The root one is rational, so this also preserves the arithmetic
action.

For the midpoint calculation put \(A=1/z_0,\ A'=1/z_1\) and
\(\mathsf B(A)=B(1/A)\). In the chart take \(u^{-1}=t_*^{-1}(1+y)\)
and \(A=A_c(1+w)\), both increments of depth \(H=s_*/2\) in the
\(t_*\)-valuation; after division by \(t_*^H\) they are the free
affine coordinates. Use \(t_*=\pi^2\) to clear the denominator.
This radicial extension identifies the absolute Galois groups
and has unchanged residue field, so the resulting maps retain
the full Weil action.
Writing \(r=b_0/(c_h A^L)\), tame implicit inversion gives
\(A'=A(1+rV(A^{-1},r))\) where \(V\in k[[A^{-1},r]]\),
\(V(0,0)=1\). The displacement \(r\) has depth \(\delta\).
In the finite-unit realization of the character \(\eta\), the
relative linear unit is
\[
 K(S)=(1+A'S)/(1+AS),\qquad
 [S^j](K-1)=(b_0/c_h)A^{j-L}V(A^{-1},r).
\]
After division by the centre \(K_c\) the \(j\)-th nonconstant
coefficient has depth at least \(\delta+H-nj\). This follows by
expanding the indicated power series in the relative variations
of \(A,b_0\); inverse factors from \(K_c\) have an extra displacement
\(\delta\). The truncation through degree \(h/2\) specializes to the
identity, since \(\delta+H>nh/2\). The quadratic errors in removing
that truncation have positive depth since \(2(\delta+H)>nh\).
Thus the phase is the ordinary linear functional of
\(K/K_c-1\), with no uncomputed scalar refinement.

Its linear Taylor terms are, to character precision,
\[
 A'\,db_0+(A'+A)\mathsf B'(A)\,dA.
\]
Indeed the linear term of \(K/K_c\) is
\(S\,dA'/(1+A'S)+S\,dA/(1+AS)\); use the ordinary coefficient
\(A^2\mathsf B'(A)\) and \(d\mathsf B(A')=d\mathsf B(A)+db_0\).
Terms of ordinary degree at most \(h/2\) may be restored in this
calculation, since the low coefficient differences specialize to zero.
At the centre \(A'=1/t\) the first derivative cancels the ordinary term; the second cancels the exact kernel derivative by
the definition \(b'_0=(A'+A)\mathsf B'(A)\).

In degree two of the chart increments, only the coefficient \(j=h\)
can contribute: \(\delta+2H=nh\). In it replace \(V\) by one and
the \(K_c^{-1}\) factor by its constant term, since any other
coefficient raises the valuation by \(\delta\) or \(n\). Terms cubic
in the increments have positive valuation. The leading coefficient
of the ordinary character of \(\eta\) is \(c_h\); the surviving
degree-two polynomial is therefore exactly that of \(b_0 A\).
For \(\Theta(u)\) one must keep the odd midpoint term
\(\lfloor s_*/2\rfloor\,\overline{\beta\,y^2}\): in its linear-unit quotient split degrees through \((s_*-1)/2\);
the low factor specializes to one, and exactly \(\lfloor s_*/2\rfloor\)
high--low products at degree \(s_*\) remain. Together with
\(b_0=b_{0,c}(1+y)^{s_*-n}\), this gives the special plane
\({\rm AS}(C_0[Y W+(n/2)Y^2])\) in the reduced coordinates, with
\(C_0=\overline{t_*^{s_*}\beta}\ne0\). Its arithmetic compact line
is \(+q\), by integration in \(W\). It is clean at the boundary by Lemma~\ref{rev-odd-chart}:
replace the square term by its linear Artin--Schreier equivalent
and translate \(W\) by a constant in \(k\). Both operations
preserve the arithmetic line, and the translation extends to
the compactification.

To apply the splitting to this one branch, let \(K\) be the
nearby cycles on the compactified chart, with the centre and
common shift removed, and \(j\) the affine inclusion.
The simple Hensel root gives maps
\(\mathcal L\to j^*K\to\mathcal L\) with composite one
for the displayed affine line sheaf \(\mathcal L\).
Indeed the selected sheet and its complement are defined over
the henselian chart and nearby cycles preserve their direct sum.
By adjunction the composite
\[
 j_!\mathcal L\longrightarrow K\longrightarrow Rj_*\mathcal L
\]
is the canonical map, hence an isomorphism by cleanness.
This gives an arithmetic summand even in the presence of the
other sheets. Proper base change and restoration of the centre
give \(g_\chi\theta'(-1)\) in the restricted generic cohomology.

For precision concerning ranks, the operation in \(1/z_0\) just used
is the local inverse-slope Fourier functor on the \(>1\) part,
with possible extra contributions at most one from the finite line.
The new induced centre is irreducible of rank \(s_*-n\): its slope
\(s_*/(s_*-n)\) has that reduced denominator. The nearby-cycle split map of Lemma~\ref{rev-odd-chart}
injects it into the indicated inverse transform. Fourier
inversion cancels the affine Tate line, so after restriction
and division by \(\eta\) we obtain the raw new rank-\(n\)
block times \(g_\chi\), of slope \(s_*/n\in(1,h)\).
A term of slope at most one before restriction would have
slope at most \(L=h-1\) after the tame pullback and hence
exactly \(h\) after division. The original auxiliary tame
summands multiplied by \(\chi\) give the inductions computed
above. On their matching sheet division by \(\eta\) leaves
tame data, and on every distinct sheet it leaves slope \(h\).
Thus the block comes from the transform of \(\nu W\chi\).

Adjoin the \(L\)-th roots of unity to the constants.
The cover is then cyclic, since all the simple residue
roots for the ratios of the branches lift by Hensel's lemma.
Over \(K\) this enlargement is unramified, possibly of even
degree. The slope of \(W'\) still has reduced denominator
\(n\), so Swan integrality gives irreducibility there.
Distinct branches have leading \(z\)-ratio a nonidentity
\(L\)-th root of unity. Their \(\eta\)'s differ in degree
\(h\), since \((h,L)=1\). This scalar difference has slope
\(h>s_*/n\), so the corresponding twisted blocks are
inequivalent. Mackey's criterion gives irreducibility of the
induction over the enlarged constants and hence over \(B\).
The nonzero map is an isomorphism by rank \(nL\), also for
\(L=1\).

For clarity, let \(P\) be the constant line of Frobenius
value \(\sqrt q\). By Lemma~\ref{lem:even-rank-fourier-normalization}
the two raw wild blocks above are \(P\nu W\) and \(P\nu W'\).
Both use the permutation sign of the same odd degree
\(s_*-n\) over \(k\). The Tate line from the plane has already
cancelled with Fourier inversion. The common factor \(P\)
commutes with Fourier transformation and pulls through
induction unchanged since \(K/B\) is totally ramified.
Cancelling it gives \eqref{rev-odd-eq-20-2} with the full
factor \(g_\chi\).

\end{proof}

\subsection{Pairing two local Fourier transforms}

\begin{lemma}[Tame twists of the normalized Fourier block]
\label{lem:fourier-tame-covariance}
In Lemma~\ref{lem:even-rank-fourier-normalization}, assume \(r>n\)
and write \(W(\zeta,\beta)\) for the normalized block. For every
tamely ramified quasi-character \(\mu\) of \(F^\times\),
\[
 W\bigl(\zeta(\mu\circ N_{E/F}),\beta\bigr)
                  =W(\zeta,\beta)\otimes\mu.
\]
\end{lemma}
\begin{proof}
Compare the two Fourier kernels for the original datum and its tame
twist. On a common valuation cover use the chart exponents
\(H=r/2+1/4\) and \(J=r/2-1/4\).
The first-coordinate character variation is ordinary since \(2H>r\),
and the second-coordinate variation of \(\mu\) is trivial since
\(J>0\). As \(H+J=r\), the special kernel is
\(\AS(cvw)\), with \(c\ne0\).
Lemma~\ref{rev-odd-chart} gives its arithmetic Tate line in degree two.
The two Fourier shifts and the Tate twist in Fourier inversion cancel
this line, so the induced map retains the full tame and unramified
values of \(\mu\).

The other summand comes from tame monodromy and has no inverse slope
greater than one. The isolated summand at infinity has rank
\(d=r-n\) and Swan conductor \(r\). Since \(\gcd(r,d)=1\),
Swan integrality makes it irreducible, so the nonzero map is an
isomorphism on this summand. The coefficient \(\beta\), the degree
\(d\), and its Frobenius permutation are unchanged. Hence the
normalizing sign \(-\delta\) is the same on both sides, proving the
arithmetic identity. In particular, if
\(e=\zeta(\beta)^{-1}\Psi\Res(\beta\,dT/T)\),
Lemma~\ref{lem:even-rank-fourier-normalization} gives
\(\eps(1/2,W\otimes\mu,dT/T)=e\mu(N_{E/F}\beta)^{-1}\).
\end{proof}

\begin{proposition}[The Fourier pairing with no leading cancellation]
\label{prop:two-fourier-pairing}
For \(i=1,2\), let \(W_i\) be the normalized block of
Lemma~\ref{lem:even-rank-fourier-normalization}, with data
\((E_i/F,\beta_i,\zeta_i)\), rank \(n_i\), and odd Swan conductor
\(s_i>n_i\). Suppose \(n_1\in\{2,4\}\) and \(n_2=2\). Put
\[
 F_i(Y)=N_{E_i/F}(Y+\beta_i),\qquad
 c_i=\overline{T^{s_i}N_{E_i/F}(\beta_i)}.
\]
Assume that \(s_1/n_1\ne s_2/n_2\), or that \(n_1=n_2=2\)
and \(c_1\ne c_2\). Then \(W_1\otimes W_2\) has Swan conductor
\(S=\max(n_2s_1,n_1s_2)\), and for the logarithmic character,
\begin{equation}\label{rev-odd-eq-16-1}
 \eps(1/2,W_1\otimes W_2,dT/T)
  =\zeta_1(F_2(\beta_1))^{-1}\zeta_2(F_1(\beta_2))^{-1}
  =:E_{\rm end}.
\end{equation}
The spectral factor is \(q^{S(1/2-z)}\).
\end{proposition}
\begin{proof}
It suffices to use unitary labels and compute phases; arbitrary
unramified twists restore the absolute values. Put \(d_i=s_i-n_i\).
Choose a uniformizer \(v_i\) of \(E_i\) so that
\[
 t_i=v_i^{n_i}A_i(v_i),\qquad b_i=\ell_i v_i^{-d_i},\qquad
 \beta_i=b_i/t_i,\qquad c_i=A_i(0)^{d_i}\ell_i^{n_i},
\]
where \(T\mapsto t_i\) is the degree-\(n_i\) field map and
\(A_i(0),\ell_i\in k^\times\). It may be inseparable.
The character \(\theta_i=\zeta_i\AS(-\beta_i)\)
has ordinary differential \(\beta_i\,db_i/b_i\), since
\(d\beta_i=\beta_i(db_i/b_i-dt_i/t_i)\).
Globalize this character as the finite-unit sheaf on the \(v_i\)-torus
used in the proof of Lemma~\ref{lem:even-rank-fourier-normalization}, with its tame and unramified factors. It is tame at
\(v_i=\infty\). Push forward by \(b=b_i\), and extend by zero at \(b=0\)
to obtain \(\mathcal R_i\) on \(\mathbf A_b^1\). Denote its punctured
local representations at infinity and zero by \(R_i,D_i\), respectively.
Transport the tame \(D_i\) to \(F\) by \(b\mapsto T\).
We use the arithmetic Fourier transform, shifted by \([1]\). Its restriction
to the finite \(X\)-line is lisse of rank \(s_i\). Indeed its finite
fibres are the degree-one compact cohomology on the torus twisted by
\(\AS(bX)\), with Swan \(s_i\) at infinity; the strict
slope \(s_i/d_i>1\) keeps this Swan conductor constant for finite \(X\).
The boundary sum on the compactified \(b\)-line is
\(2d_i+s_i\), including at \(X=0\). Thus
\cite[Theorem~2.1.1(ii) and Corollary~2.1.2]{LaumonSemi}
apply as in Lemma~\ref{lem:Fourier-cohomology-evaluation}.
The wild germ has no invariants or coinvariants, so duality
kills the second compact cohomology on every fibre.
At \(T=1/X=0\), local stationary phase gives the wild block
\(\widetilde W_i\) of rank \(n_i\), Swan \(s_i\), and a tame block
\(K_i\) of rank \(d_i\) from \(b=0\). Semisimplification suffices for
zero-extension local constants.

On the tame fibre product \(b_1=b_2\), a field component has
ramification index \(\operatorname{lcm}(d_1,d_2)\) over
\(k((1/b))\). If \(g=\gcd(d_1,d_2)\), the two pulled-back Swans
are \(s_1d_2/g\) and \(s_2d_1/g\). These are odd and distinct
when the original slopes differ. In the remaining case,
\(n_1=n_2=2\) and \(s_1=s_2=s\); write \(d=s-2\).
Over an algebraic closure of the constants the components are
\(v_2=wv_1\), with \(w^d=\ell_2/\ell_1\).
The leading term of \(\beta_1+\beta_2=b(1/t_1+1/t_2)\)
cancels precisely when \(w^2A_2(0)=A_1(0)\).
Such a component exists exactly when \(c_1=c_2\), because squaring
is bijective on the constants. Thus there is no cancellation under
the stated hypotheses, and
\[
 \Sw_{b=\infty}(R_1\otimes R_2)
            =\max(s_1d_2,s_2d_1).
\]

Write \(u_i=\zeta_i(t_i)\) and
\(e_i=\zeta_i(\beta_i)^{-1}\Psi\Res(\beta_i\,dt_i/t_i)\).
Lemma~\ref{lem:even-rank-fourier-normalization} gives the determinant,
standard factor, and normalization of each wild block, over every
constant extension.
Integration in \(X\) of \(\AS((b_1+b_2)X)\) gives the global Fourier identity
\[
 R\Gamma_c(\mathbf A_X^1,\widehat{\mathcal R}_1\otimes
       \widehat{\mathcal R}_2)
 =R\Gamma_c(\mathbf G_{m,b},\mathcal R_1\otimes\mathcal R_2)(-1).
\]
The two Fourier shifts cancel the fibre shift \([-2]\); the Tate twist
has positive phase.

Taking compact Euler characteristics in the two-kernel identity
gives
\[
 \Sw(W_1\otimes W_2)
 =s_1s_2-s_1d_2-s_2d_1+
               \Sw_{b=\infty}(R_1\otimes R_2)
 =\max(n_2s_1,n_1s_2).
\]
Every break therefore attains the usual tensor upper bound, so the
tensor has no inertia invariants.

We apply the identity \eqref{eq:loc-line} with \(dX,db\)
on the two affine lines. The left has the single zero-extension
local factor at \(X=\infty\); the right has the two at \(b=0,\infty\).

The tame \(K_i\) is \(D_i\) with an unramified Gauss multiplier
on each irreducible tame summand. For a Frobenius orbit of length
\(a\) induced from a tame \(\mu\) over \(k_a\), the multiplier at
Frobenius to the power \(a\) is \(-G_a\) with
\(G_a=\sum_{y\in k_a^\times}\mu(y)^{-1}\Psi_a(y)\).
This is the finite Fourier sum of the Kummer sheaf; change variable
\(y\mapsto y/X\) and use \(T=1/X\) to see that the original local
tame inertia character is preserved. The trivial summand gives
\(G_a=-1\) and multiplier \(+1\).

In the product at \(X=\infty\), replacing \(K_i\) by \(D_i\)
does not change the phase. Against \(\widetilde W_j\) the unramified
exponent of each orbit over its constant extension is \(s_j-n_j=d_j\),
since \(dX=T^{-2}dT\). Against the tame block it is \(-d_j\), including
invariant summands because these factors are \(\eps_0\). Unramified
induction gives the cancellation before splitting the orbits. Write
\(a_i=\det D_i(T)\). The factors for \(D_1\otimes D_2\) at \(b=0\)
and \(X=\infty\) differ in phase by \(a_1^{2d_2}a_2^{2d_1}\),
from changing \(dT\) to \(T^{-2}dT\). Thus, writing each
\(\eps_0\) below for its phase (divide by its positive modulus),
\begin{equation}\label{rev-odd-eq-16-2}
 \eps_0(\widetilde W_1\otimes\widetilde W_2,dX)
  \prod_{i\ne j}\eps_0(\widetilde W_i\otimes D_j,dX)
 =\eps_0(R_1\otimes R_2,db)\,a_1^{2d_2}a_2^{2d_1}.
\end{equation}

To compute the endpoint norms on the critical trait, take the tensor algebra \(\mathcal A=E_1\otimes_{k((1/b))}E_2\)
through the two tame maps. The diagonal is \(b_1=b_2\).
Every field component \(L\) has ramification index
\({\rm lcm}(d_1,d_2)\) over \(k((1/b))\); its residue field may extend
\(k\). Write \(g=(d_1,d_2)\). The two pulled-back Swans on \(L\)
are \(s_1d_2/g,s_2d_1/g\); their maximum is odd, and the
leading terms do not cancel, as proved above. For the product the
ordinary coefficient relative to \(db/b\) is \(P=\beta_1+\beta_2\).
On the strict upper half of the larger Swan the norm of a principal
unit is its linear trace to the required precision: each higher
symmetric term has at least twice the input depth before descent.
Since every ramification degree here is odd, trace--residue transitivity
identifies the resulting differential with the sum of the two original
ones. The larger Swan is odd, so the centred Tate integral has no
even middle term.

For each odd tame component \(L\), the induction constant for
\(db\) is one by the tame-induction calculation in the proof of
Lemma~\ref{lem:even-rank-fourier-normalization}. Its permutation
determinant is unramified, so a unit in the tame uniformizer
equation does not change the constant. Constant extensions also
have constant one because \(db\) has even order \(-2\);
transitivity gives the assertion for \(L\).

In the Tate factor the Artin--Schreier character at \(P\) is one,
since \({\rm Res}\,P\,dP/P=0\). Its value on \(b\), from
\(db=b\,db/b\), cancels the Tate additive factor
\(\Psi{\rm Res}\,P\,db/b\). Applying the preceding residue identity to each rank-one factor gives
\[
 B_i:=\eps_0(R_i,db)=\zeta_i(b_i/\beta_i)=u_i .
\]
In the product the exact phase at \(b=\infty\) is
\(\prod_{i\ne j}\zeta_i(b_i)^{d_j}/\zeta_i(N_{\mathcal A/E_i}P)\).

For the cross norm set \(t=t_i,\ y=\ell_j/b\). In
\(T_j(v)+t=U_j(v,t)P_j(v,t)\) take the Weierstrass polynomial
monic of degree \(n_j\). Then \(U_j(v,0)=A_j(v)\),
\(N_{E_j/F}v=t/U_j(0,t)\). Put
\(J_j(t,y)=N_{v^{d_j}=y}(U_j(v,t)/A_j(v))\). Interchanging the
two monic resultants gives
\[
 N_{\mathcal A/E_i}P
 =\beta_i^{d_j}F_j(\beta_i)\,J_j(t,y)/(N_{E_j/F}\beta_j).
\]
Indeed the norm of \(1+t/T_j(v)\) is \(J_j\) times
\(\prod_{T_j(v)=t}(1+v^{d_j}/y)\); each factor is \(1+b/b_j(v)=1+\beta_i/\beta_j(v)\).
The equality uses multiplicities even for inseparable \(T_j\). Next
\[
 J_j(t,0)/(N\beta_j)=t^{s_j}/c_j,\qquad
 J_j(t,y)/J_j(t,0)\in1+ty\,k[[t,y]].
\]
The first is direct evaluation at \(v=0\), the second follows by
setting \(t=0\) and \(y=0\). The last correction has depth at least
\(s_i=n_i+d_i\) and is killed by \(\zeta_i\). In fact
\(\beta_i t_i/b=1\), and the only possible residue is a constant
multiple of \({\rm Res}\,dt_i/t_i=n_i=0\) in characteristic two.
The exact result is
\begin{equation}\label{rev-odd-eq-16-3}
 \eps_0(R_1\otimes R_2,db)
 =E_{\rm end}\,u_1^{-n_2}u_2^{-n_1}\zeta_1(c_2)\zeta_2(c_1).
\end{equation}

For the tame block put \(a_i=\det D_i(T)\), as above, and let
\(\delta_i\) be the Frobenius sign on the tame permutation set of
degree \(d_i\). The single-block calculation in the proof of
Lemma~\ref{lem:even-rank-fourier-normalization} gives
\[
 a_i u_i/e_i=\delta_i,\qquad
 (\det D_i)|_{k^\times}=\zeta_i^{-1}|_{k^\times}.
\]
It also gives the equality of phases
\(\widetilde W_i=\unr(-\delta_i)W_i\).
We apply Lemma~\ref{lem:fourier-tame-covariance} on each constant-field
orbit of the tame representation \(D_j\). Changing from \(dT/T\)
to \(dX=T^{-1}dT/T\) gives
\[
 \eps_0(W_i\otimes D_j,dX)
 = (e_i/u_i)^{d_j}\det D_j(T^{-n_i}/N_{E_i/F}\beta_i).
\]
Equivalently check this on every tame Frobenius orbit using unramified
induction and the tame scalar comparison for the restricted \(W_i\).
The \(T^{-n_i}\) comes from \(dX=T^{-1}dT/T\).
There is an unramified sign if a block is normalized anew over
a degree-\(f\) constant extension. The permutation sign there is
\(\delta_{i,k}^f\); the new block is
\(\unr((-1)^{f-1})\) times the restriction.
This cancels in a ratio of tame twists. In the absolute orbit formula
the logarithmic sign \((-1)^{(f-1)s_i}\) of restriction is precisely
the sign from the determinant of the induced tame character at the
argument of odd valuation \(s_i\) (valuation \(d_i\) for \(dX\)).
The unramified induction constant to the even power \(n_i\) is one.

Write \(\widetilde W_i=\mathrm{unr}(\nu_i)W_i\) in phase, with \(\nu_i=-\delta_i\).
Putting \(S=\max(n_2s_1,n_1s_2)\), the total exponent for each
\(\nu_i\) on the left of \eqref{rev-odd-eq-16-2} is
\(P=S-n_1n_2+d_1d_2=\max(s_1d_2,s_2d_1)\).
Both \(P,d_j\) are odd, so \(\nu_i^P=(-a_i u_i/e_i)^{d_j}\).
Converting the mixed \(dX\) factor to \(dT/T\) multiplies by
\(u_1^{n_2}u_2^{n_1}\). Substituting \eqref{rev-odd-eq-16-3} in \eqref{rev-odd-eq-16-2} and cancelling the
two odd minus signs gives the ratio to \(E_{\rm end}\) as
\[
 \frac{\zeta_1(c_2)\zeta_2(c_1)a_1^{d_2}a_2^{d_1}}
 {\det D_2(T^{-n_1}/N\beta_1)\det D_1(T^{-n_2}/N\beta_2)} .
\]
The displayed argument of \(\det D_j\) has valuation \(d_i\) and
unit residue \(c_i^{-1}\), since
\(\overline{T^{s_i}N_{E_i/F}\beta_i}=c_i\) by Weierstrass preparation.
The tame value is exactly \(a_j^{d_i}\zeta_j(c_i)\), proving \eqref{rev-odd-eq-16-1}.

\end{proof}

\subsection{Unramified restriction of quadratic types}

\begin{theorem}[The quadratic type under unramified restriction]
\label{thm:quadratic-unramified-unit-lift}
Let \(F\) have characteristic two, let \(M/F\) be unramified
of degree \(d_M\), and let \(\tau\) be a scalar-minimal
supercuspidal representation of \(\GL_2(F)\) with positive
odd Swan conductor \(r_\tau\). If its minimal type has field
\(E_\tau\), coefficient \(\beta_\tau\), and field
quasi-character \(\vartheta_\tau\), then
\[
 \tau_M=\rec_{2,M}^{-1}
       \bigl(\rec_{2,F}(\tau)|_{W_M}\bigr)
\]
has the corresponding minimal type over \(M\), with the same
coefficient \(\beta_\tau\) and field quasi-character
\begin{equation}
 \lambda_{\tau,M}
   =\unr_{E_\tau M}((-1)^{d_M-1})
             (\vartheta_\tau\circ N_{E_\tau M/E_\tau}).
 \label{eq:quadratic-unramified-type-label}
\end{equation}
This includes every unit value and the value on a uniformizer,
and permits an inseparable type field \(E_\tau/F\).
\end{theorem}
\begin{proof}
We apply Proposition~\ref{prop:tamelabel} over \(F\).
Frobenius permutes the \(d_M\) embeddings cyclically, so the
permutation determinant takes \(T\) to \((-1)^{d_M-1}\).
This gives \eqref{eq:quadratic-unramified-type-label} on the whole
field. One can also see the sign directly. By Lemma~\ref{rev-constant-quadratic-type}
the norm label is admissible for the extended ordinary character.
The raw block of Lemma~\ref{lem:even-rank-fourier-normalization}
commutes with extension of constants. Its permutation sign becomes
the \(d_M\)-th power of the old one, whereas the initial minus
sign occurs once in the new normalization. The discrepancy is
\((-1)^{d_M-1}\), also at Swan one. An unramified sign on the
field label twists the block by the same sign since the field is
totally ramified. Lemma~\ref{lem:quadratic-fourier-normalization}
then gives the stated restriction. For scalar translates use
\(\det_F=N_{E_\tau/F}\) on the multiplication algebra and
transitivity of norms after extension of constants. The proof uses
the type field, including in the inseparable case.
\end{proof}

The stability argument next uses the polynomial identities of Lemma~\ref{rev-unr-polynomial-lemma}. Those identities and the associated integral transports remain together with their complete setup in Section~\ref{rev-unr-section}; their later applications also include period-two types.

\section{Local factors of quadratic pairs}\runningguide{Part \thepart\quad\S\thesection\qquad Local factors of quadratic pairs}
\label{sec:quadratic-pair-factors}

These pair comparisons supply shared input to unramified quadratic
induction (Lemma~\ref{rev-period-arithmetic}) and the Langlands
classification (Proposition~\ref{rev-segments}). Let
\(\tau_1,\tau_2\) be quadratic supercuspidals over \(F\), and put
\(\rho_i=\rec_{2,F}(\tau_i)\). For every spectral parameter \(s\)
and nontrivial additive character \(\psi\),
Corollary~\ref{cor:local-quadratic-pairs} proves
\[
 \gamma(s,\tau_1\times\tau_2,\psi)
   =\gamma(s,\rho_1\otimes\rho_2,\psi).
\]
It also identifies the \(L\)- and epsilon factors, including their duals.
The proof combines the Fourier pairing of
Proposition~\ref{prop:two-fourier-pairing} with the independent angular
and common-presentation calculations of
Lemmas~\ref{lem:period-equal-rank-angular-cells}
and~\ref{lem:period-common-ordinary-presentation}, which handle the
component on which the leading characters cancel.

\subsection{Minimal ramified pairs and cancellation}

\subsubsection{Distinct leading characters and the exceptional component}

\begin{proposition}[Two quadratic Fourier parameters at distinct leading characters]
\label{prop:local-quadratic-fourier-pair}
Let \(W_i=\rec_{2,F}(\tau_i)\), where \(\tau_i\) are unitary,
scalar-minimal, ramified quadratic supercuspidals in characteristic
two with positive odd Swan conductors \(s_i\), at least one of them greater than one. Let \(E_i,\beta_i,\zeta_i\)
be their type fields, ordinary coefficients and field characters
in the normalization of Proposition~\ref{prop:two-fourier-pairing}.
Write \(f_i(Y)=N_{E_i/F}(Y+\beta_i)\) and
\(c_i=\overline{T^{s_i}N_{E_i/F}(\beta_i)}\).
If \(s_1\ne s_2\), or if \(s_1=s_2\) and \(c_1\ne c_2\),
the tensor has Swan conductor \(2\max(s_1,s_2)\). Its epsilon
factor at the centre for the logarithmic character, and the
Rankin--Selberg factor of the two types in the same normalization,
both equal
\[
 \zeta_1(f_2(\beta_1))^{-1}\zeta_2(f_1(\beta_2))^{-1}.
\]
\end{proposition}
\begin{proof}
First suppose both Swan conductors exceed one. We apply Lemma~\ref{lem:quadratic-fourier-normalization} for the
individual rank-two parameters and Proposition~\ref{prop:two-fourier-pairing}
for their tensor. In its notation
\(n_1=n_2=2\), \(d_i=s_i-2\), \(b_i=\ell_i v_i^{-d_i}\),
\(t_i=v_i^2 A_i(v_i)\) and
\(c_i=A_i(0)^{d_i}\ell_i^2\). The integration of the two
Fourier kernels giving \eqref{rev-odd-eq-16-2} applies to these
ranks. On a component of the fibre product over \(b\), the two
rank-one Swans are \(s_1d_2/g,s_2d_1/g\), with
\(g=\gcd(d_1,d_2)\). For unequal \(s_i\) these are distinct
and odd. For equal \(s_i=s\), write \(d=s-2\). Over the
algebraic closure of the constants the components are
\(v_2=w v_1\), with \(w^d=\ell_2/\ell_1\). The leading
coefficient of \(\beta_1+\beta_2=b(1/t_1+1/t_2)\) cancels exactly
when \(w^2 A_2(0)=A_1(0)\). Such a component exists exactly when
\(c_1=c_2\), since squaring is bijective on the constants.
Thus every component in the asserted range has the indicated odd Swan conductor.

To determine the conductor on the Fourier side, take compact
Euler characteristics in the two-kernel identity preceding
\eqref{rev-odd-eq-16-2}. Write \(S=\Sw(W_1\otimes W_2)\).
The transforms are lisse on the affine line, and their tame ranks
at infinity are \(d_i\). Grothendieck--Ogg--Shafarevich gives
\[
 S=s_1s_2-s_1d_2-s_2d_1+
                 \Sw_{b=\infty}(R_1\otimes R_2).
\]
The last term is \(\max(s_1d_2,s_2d_1)\) by the component
calculation. This gives \(S=2\max(s_1,s_2)\). Every break
therefore attains the upper bound \(\max(s_1,s_2)/2\); in
particular there are no inertia invariants.

We apply the Tate evaluation and Weierstrass norm calculation
of \eqref{rev-odd-eq-16-3} on these same components.
They require precisely that the sum of ordinary coefficients
have the indicated odd depth. The exponent of each single-block
normalization sign in \eqref{rev-odd-eq-16-2} is
\(S-4+d_1d_2=\max(s_1d_2,s_2d_1)\), which is odd.
The tame determinant cancellation following
\eqref{rev-odd-eq-16-3} thus gives the displayed character product
with its Frobenius phases.

It remains to treat a Swan-one factor \(W_L\) against a factor
\(W_H\) of Swan \(s=2a-1\ge3\). Both have a single break. On every
upper group strictly above \(1/2\) the low factor is trivial, so
the tensor is pure of break \(s/2\) and has Swan \(2s\).
The determinant \(\omega_L=\det W_L\) is tame. The virtual
representation \(W_L-\omega_L-\mathbf1\) has dimension zero,
trivial determinant and largest break \(1/2<s/4\).
The variation formula \cite[Theorem~4.6]{DeligneHenniart}, applied with \(W_H\), gives
\[
 \eps(W_H\otimes W_L)
 =\eps(W_H)\eps(W_H\otimes\omega_L)
 =\zeta_H(\beta_H)^{-2}\zeta_L(N_{E_H/F}\beta_H)^{-1}.
\]
Here the second equality uses the tame-twist calculation in
Lemma~\ref{lem:quadratic-low-scalar-gj} and the identification in
Lemma~\ref{lem:quadratic-fourier-normalization}. The additive phase
in the standard factor squares to one. To recover the displayed
resultant, write \(f_i(Y)=Y^2+p_iY+n_i\).
Then \(v_F(p_L)\ge0,\ v_F(n_L)=-1,\ v_F(p_H)\ge1-a\)
and \(v_F(n_H)=-s\). Thus
\(f_H(\beta_L)/n_H\in U_{E_L}^{s}\), which the Swan-one type label
kills. The unit \(f_L(\beta_H)/\beta_H^2\) lies in \(U_{E_H}^s\).
Its ordinary character value comes from
\[
 \Tr_{E_H/F}(p_L+n_L/\beta_H)=2p_L+n_Lp_H/n_H
                                      \in T\OO_F .
\]
This trace is zero for an inseparable high field. The original label
therefore kills the second unit as well, which proves the claimed
phase for these Swans.

Lemma~\ref{lem:native-quadratic-resultant} gives the same product
and the stated conductor in the automorphic equal-rank integral. The
determinant and central-character identities restore all additive
characters.
\end{proof}

\begin{corollary}[The single component with cancellation]
\label{cor:local-quadratic-exceptional-component}
In the same notation, if \(s_1=s_2=s\ge3\) and \(c_1=c_2\), the tensor
has Swan conductor \(s+\Sw(\Theta)\), where \(\Theta\) is the
product of the two rank-one characters on the component on which
their leading coefficients cancel.
\end{corollary}
\begin{proof}
The root \(w^2=A_1(0)/A_2(0)\) is unique and belongs to the residue
field. In the notation used to construct the Fourier transforms, the
character there is
\(\Theta=\theta_1(v_1)\, [v_2=w v_1]^*\theta_2\),
where the first factor denotes the character on the \(v_1\)-trait.
The last ordinary digit cancels there. On the other \(d-1\)
geometric components the Swan on the inducing trait is \(s\).
Tame induction and the preceding Euler-characteristic identity give
\(S=s^2-2s(s-2)+(d-1)s+\Sw(\Theta)=s+\Sw(\Theta)\).
For the root number, \eqref{rev-odd-eq-16-2} retains the Tate
factor on this component, including its degree-zero-stalk convention
and the induction factor for \(db\). The conductor calculation alone
does not evaluate its comparison with the automorphic angular integral.
\end{proof}

\subsubsection{Common ordinary coefficients}

\begin{proposition}[The central phase for inverse central characters]
\label{prop:inverse-central-phase}
Let $F$ have characteristic two, and let $\pi_1,\pi_2$ be quadratic supercuspidals with $\omega_{\pi_1}\omega_{\pi_2}=1$. For their two-dimensional Weil parameters $\rho_1,\rho_2$,
\[
 \eps(\tfrac12,\pi_1\times\pi_2,\psi)
 =\eps(\tfrac12,\rho_1\otimes\rho_2,\psi)=1.
\]
\end{proposition}
\begin{proof}
For the automorphic functional equation write $w=\left(\begin{smallmatrix}0&1\\1&0\end{smallmatrix}\right)$ and $\Phi^\#(r)=\widehat\Phi(rw)$, using self-dual measures. The identity
$w\,{}^tg^{-1}=(\det g)^{-1}gw$ and right translation by $w$ replace the dual integral at $s=1/2$ by the original integral with $\Phi^\#$; its two determinant characters cancel. Integrating over the scalar centre first, the original integral sees its row test only through
\[
 \int_{F^\times}\Phi(tr)|t|\,d^\times t
 =C\int_F\Phi(tr)\,dt,\qquad r=e_2g.
\]
The pairing in $\Phi^\#$ is $(x,y)\mapsto\psi(x_1y_2+x_2y_1)$. For $r=e_2$, one-dimensional Fourier inversion yields
$\int_F\Phi^\#(te_2)dt=\int_F\Phi(te_2)dt$. The same holds for every nonzero row $r$, since $\SL_2(F)$ acts transitively on such rows and preserves the pairing and measure. Thus the original and dual integrals agree. Opposite real unramified twists make the two supercuspidals unitary, so these integrals are absolutely convergent at $1/2$, and some original integral is nonzero there by the zeta-ideal theorem. The gamma factor is therefore one. Since $\pi_i^\vee\simeq\omega_{\pi_i}^{-1}\pi_i$, the two Euler factors at $1/2$ coincide, giving the epsilon assertion.

On the Weil side the two alternating determinant pairings induce a symmetric pairing on \(\rho_1\otimes\rho_2\) with values in \(\det\rho_1\det\rho_2=1\). Its determinant is also trivial. The orthogonal epsilon formula in characteristic two gives phase one by Lemma~\ref{lem:loc-orthogonal}.
\end{proof}

\begin{proposition}[The quadratic pair with a common ordinary coefficient]
\label{prop:local-quadratic-common-coefficient}
Suppose the two minimal quadratic types in
Proposition~\ref{prop:local-quadratic-fourier-pair} have the same
embedded field \(E\), the same ordinary coefficient \(\beta\),
and Swan conductor \(s=2a-1\ge3\). Their field characters
\(\zeta_1,\zeta_2\) may differ. Put \(X=T^a\beta\) and
\(\varphi=\zeta_1\zeta_2\). The arithmetic and Rankin--Selberg
factors agree, with their Tate factor on \(E\). Their common
Swan conductor is \(s+\Sw_E(\varphi)\).
\end{proposition}
\begin{proof}
At the logarithmic differential, Lemma~\ref{lem:native-quadratic-common-tate} computes the automorphic integral by the row map in the power basis \((1,X)\).
Restoring the logarithmic character gives
\[
 \varphi(T)^{2a}
 \eps_E(1/2,\varphi,z\mapsto\psi_F(T^{-a}[X]z)),
 \qquad [X](A+BX)=B.
\]
The calculation is over the base field of the two quadratic types.
It applies because their ordinary characters cancel and
\(\varphi|_{U_E^a}=1\).

For the Weil calculation fix the first label and vary the second
from \(\zeta_1^{-1}\) to \(\zeta_1^{-1}\varphi\). Write
\(d=s-2\), \(b=\ell v^{-d}\), \(T=t(v)\), and
\(c=\overline{T^s N_{E/F}(\beta)}\), using the same Fourier chart
for both. The two wild blocks have the same normalization sign,
so their unramified signs cancel in their tensor for every
\(\varphi\), even when the conductor changes. In
\eqref{rev-odd-eq-16-2} the mixed factors are
\((e_i/u_i)^d\det D_j(T^{-2}/N\beta)\) for the normalized blocks,
as in the proof of Proposition~\ref{prop:two-fourier-pairing}.
Here \(a_i u_i/e_i=\delta\) is the same permutation sign for
both factors, and
\(\det D_j(T^{-2}/N\beta)=a_j^d\zeta_j(c)\).
Consequently the phase of the tensor zero-extension factor for
\(dT/T\) equals that of \(\eps_0(R_1\otimes R_2,db)\)
times \(\varphi(T)^2/\varphi(c)\).

On the exceptional component \(v_2=v_1\) the character is exactly
\(\varphi\). On every other geometric component put
\(P_w=\beta(v)+\beta(wv)\), where \(w^d=1,\ w\ne1\).
It is an ordinary coefficient of odd depth \(s\) for the
logarithmic \(b\)-differential, as in
Proposition~\ref{prop:local-quadratic-fourier-pair}.
Since \(\Sw(\varphi)\le a-1<s/2\), the centred Tate integral
on this component changes by the norm-pulled value
\(\varphi(b/P_w)\), with the component viewed through the projection
to the second field. Taking the norm on each Frobenius orbit gives
the product over the nonidentity roots. The induction constants for
\(db\) cancel in the ratio to the reference pair. The degree-zero
stalk corrections for the exceptional character and the output
tensor agree. Indeed for ramified \(\varphi\) the output has no
inertia invariants: an unramified twist between the two quadratic
types would give identical unit labels by intertwining of the
minimal character. For unramified \(\varphi\) it is
\(W_1\otimes W_1^\vee\) times the corresponding unramified
base-field character, and its one-dimensional invariant line has
the same Frobenius value as \(\varphi\), since \(E/F\) has residue
degree one. At the reference pair the two central characters are inverse, so
Proposition~\ref{prop:inverse-central-phase} gives phase one for
\(W_1\otimes W_1^\vee\). The trivial Tate character has phase
one as well. Hence the arithmetic phase is
\[
 \eps_E(1/2,\varphi,db)\,\varphi(B),\qquad
 B=\frac{T^2}{c}\prod_{w^d=1,\ w\ne1}\frac b{P_w}.
\]

It remains to identify the additive form with that of the automorphic integral. Write \(X^2+p(T)X+n(T)=0\) and \(y=1/b\).
The polynomial \(P_y(Z)=\prod_{w^d=1}(Z-t(wv))\) is the
Weierstrass polynomial in \(Z\) of
\[
 f(Z,y)=Z^d+Z^{a-2}p(Z)y+\frac{n(Z)}Zy^2.
\]
Indeed its indicated roots are distinct, since the leading term
of \(t(wv)\) is \(w^2 A(0)v^2\) and \(d\) is odd; substitution
uses \(X=T^{a-1}b\). Thus \(f=U P_y\) with a unit
\(U(Z,0)=1\). Also \(U(0,y)P_y(0)=c y^2\).
Set \(G(Z,b)=(Z^{a-1}b)^2+p(Z)Z^{a-1}b+n(Z)\).
The product defining \(B\) gives
\[
 B=\frac{T^dP_y(0)}{cP_y'(T)},\qquad
 J=\frac{T^{2a-2}}{G_Z(T,b)},\qquad
 \frac BJ=\frac{U(T,y)}{U(0,y)}\in1+Ty\,k[[T,y]].
\]
The identity follows by differentiating \(G(Z,b)=b^2 Z f(Z,y)\)
at \(Z=T\). Since \(v_E(Ty)=s\), we have \(\varphi(B)=\varphi(J)\).

The additive character \(z\mapsto\psi_F(T^{-a}[X]z)\) has residue
differential \(T^{-a-1}dX/(n'(T)+p'(T)X)\). For a separable type
field use \([X]z=\Tr_{E/F}(z/p)\) and differentiate the quadratic
equation. For a purely inseparable type field, \(p=0\) and
\(X^2=n(T)\); the assertion follows by taking the residue of
\((A(T)+XB(T))dX/n'(T)\) term by term in \(X^2\). The denominator
is a unit because \(n\) has valuation one. Multiplication by
\(T^{2a}\) changes this differential to \(J\,db\), as follows
from \(X=T^{a-1}b\) and its quadratic equation; the derivative
formula for \(G_Z\) remains valid also when \(p=0\).
Tate covariance now identifies the two displayed phases.
The conductor is the preceding corollary with \(\Theta=\varphi\);
for unramified \(\varphi=\mu\circ N_{E/F}\), the pair has Euler factor \(L_F(s,\mu)=L_E(s,\varphi)\), since the type has no nontrivial unramified self-twist. For ramified \(\varphi\) both Euler factors are one by the intertwining criterion above. The same holds for the duals, so the functional equations give the claimed epsilon identity.
\end{proof}

\subsubsection{Swan-one quadratic pairs}

\begin{definition}[The pure Swan-one quadratic types]
\label{def:quadratic-swan-one-type}
For \(u\in k^\times\), put \(E_u=F[\beta_u]\), where
\(\beta_u^2=u/T\), and let \(\frP_u\) be the radical of its
period-two chain order. Extend
\[
 \theta_u(1+Y)=\psi_F(\tr(\beta_uY)),
 \qquad Y\in\frP_u,
\]
to \(J_u=E_u^\times(1+\frP_u)\) by the trivial field character.
Let \(\tau_u\) be the compact induction of this minimal extended type
to \(\GL_2(F)\), and put \(\mathcal K_u=\rec_{2,F}(\tau_u)\).
Over a residue extension use the trace extension of \(\Psi\).
\end{definition}

\begin{lemma}[The tame orbits at Swan one]
\label{lem:quadratic-swan-one-tame-orbits}
Every scalar-minimal quadratic supercuspidal of Swan one is a tame
scalar twist of \(\tau_u\), for a unique \(u\in k^\times\).
\end{lemma}
\begin{proof}
In its companion basis write \(Z^2+pZ+n=0\) and
\(z=\overline{n/T}\). The difference from the pure multiplication
matrix for \(Z_0^2=zT\) belongs to \(P_2^2\), so after division by
\(T\) its ordinary character is unchanged on \(1+P_2\).
The two uniformizer matrices differ multiplicatively by \(1+P_2\),
so their extended inducing groups coincide. Their characters
have arbitrary quotient on \(k^\times\) and this uniformizer,
and are identical on \(1+P_2\). A tame scalar character realizes
any such quotient under determinant because the scalar residue
maps by squaring, a bijection, and \(\det M_{Z_0}=zT\) has
valuation one.
The residue \(u=\overline{n/T}\) is unchanged by conjugation of the
ordinary stratum or by a tame scalar twist, giving uniqueness.
\end{proof}

\begin{lemma}[The pure rank-two Swan-one parameter]
\label{lem:rank-two-kloosterman-parameter}
For the type of Definition~\ref{def:quadratic-swan-one-type},
\[
 \mathcal K_u\simeq
 \unr_F(-q^{-1/2})\,
 \mathcal F_\Psi^{(0,\infty)}
       (\AS_{\Psi,k((b))}(u/b)),
 \qquad \det\mathcal K_u=1.
\]
The corresponding raw Kloosterman sheaf is tame at zero, with
arithmetic graded lines of Frobenius values \(1,q\).
\end{lemma}
\begin{proof}
Write \(v^2=T\), \(\alpha^2=u\), and \(b=\alpha v\).
Then \(\beta_u=\alpha/v=u/b\). The field character is trivial,
so the rank-one Fourier input is exactly
\(\AS_\Psi(u/b)\).
Lemma~\ref{lem:quadratic-fourier-normalization}, at \(r=1\),
identifies its normalized block with \(\rec_{2,F}(\tau_u)\).
This gives the displayed sign and positive normalization.

For the arithmetic data used below, take the rank-two sheaf
\[
 \mathcal K_u^{\mathrm{raw}}(y)=
 H_c^1\!\left(\mathbb G_{m,\bar k,b},
          \AS_\Psi(u/b+yb)\right).
\]
Its infinity germ, with \(T=y^{-1}\), is the unnormalized Fourier
block. At zero the Fourier nearby-cycle sequence has special term
\(H_c^1(\mathbb G_m,\AS_\Psi(u/b))\), a line of
Frobenius value one, and quotient
\(\mathcal F_\Psi^{(\infty,0)}(1)\), of value \(q\) by
Corollary~\ref{cor:loc-small}. The first value also follows by
\(b\mapsto b^{-1}\) and the nontrivial additive-character sum.
Thus its tame graded lines at zero have values \(1,q\).
They form a single unipotent block. Indeed, with trivial
inertia there, the sheaf would extend lisse across zero.
Its infinity block has rank two and pure slope \(1/2\), so
the compact Euler characteristic on the affine line would
be \(2-1=1\) by Grothendieck--Ogg--Shafarevich. But
\(H_c^0\) vanishes by lissity and \(H_c^2\) by duality
and wildness at infinity. Thus the monodromy is nontrivial,
and its invariant line is the special term of value one.

Its determinant is tame, since a rank-one character has integral
break. The global determinant is geometrically unramified at zero,
tame at infinity, and consequently geometrically constant on
\(\mathbb G_m\). Its Frobenius value is \(q\).
Multiplication by \(\unr_F(-q^{-1/2})\) therefore
gives determinant one, including its unramified value.
\end{proof}

\begin{lemma}[Scalar factors of a pure Swan-one type]
\label{lem:pure-swan-one-scalar-factors}
For a tame quasi-character \(\mu\),
\[
 \eps_F(1/2,\tau_u\otimes(\mu\circ\det),\psi_F)
       =\mu(u/T)^{-1}.
\]
For \(\Sw(\chi)=m>0\), let \(C\) be an ordinary coefficient of
valuation \(-m\). Then
\[
 \eps_F(1/2,\tau_u\otimes(\chi\circ\det),\psi_F)
   =\chi\!\left(1+\frac{u}{TC^2}\right)^{-1}
          \eps_F(1/2,\chi,\psi_F)^2.
\]
The same formulas hold for \(\mathcal K_u\), and the logarithmic
spectral exponents are \(1\) and \(2m\), respectively.
\end{lemma}
\begin{proof}
For the period-two radical and the logarithmic trace pairing,
\[
 (\frP_u^j)^\perp=\frP_u^{1-j},\qquad
 \vol(\frP_u^j)=q^{1-2j}.
\]
In the Godement--Jacquet integral at positive \(m\), take the test
function on \(1+\frP_u^{m+1}\). Its Fourier support is
\((\beta_u+C)(1+\frP_u^m)\), where the ordinary type
character cancels. The remaining quotient has dimension two over
\(k\). For even \(m\), its normalized sum is the product of the
two middle sums in the rank-one Tate integral for \(\chi\).
For odd \(m\), choose a chain shift \(\varpi_u^2=TI_2\);
the two off-diagonal coordinates give
\[
 q^{-1}\sum_{z_0,z_1\in k}
       \Psi(\overline{CT^m}z_0z_1)=1.
\]
The constant factor is
\(\chi(N_{E_u/F}(\beta_u+C))^{-1}\). Since
\[
 \Tr_{E_u/F}\beta_u=0,\qquad
 N_{E_u/F}(\beta_u+C)=C^2+u/T,
\]
and \(\psi_F(C)^2=1\), comparison with the two rank-one Tate
integrals gives the asserted norm correction. In the tame case
the support is \(\beta_u(1+\frP_u)\), with no middle
quotient, giving \(\mu(u/T)^{-1}\).

The type has trivial central character. Its identification in
Lemma~\ref{lem:rank-two-kloosterman-parameter} and the known
rank-two correspondence give the same arithmetic factors.
For example, for \(\nu_c=\AS_{\Psi,F}(c/T)\),
the coefficient is \(C=c/T\), the rank-one factor is one, and
\[
 \eps_F(1/2,\mathcal K_u\nu_c,\psi_F)
   =\nu_c(1+uT/c^2)^{-1}=\Psi(u/c).
\]
For \(m\ge2\), the norm correction is trivial because
\(v_F(u/(TC^2))=2m-1\ge m+1\); the factor is then
\(\eps_F(1/2,\chi,\psi_F)^2\).
The support valuations give the stated spectral exponents, and
determinant covariance supplies every nontrivial additive character.
\end{proof}

For the last character and its tame variation use
Lemma~\ref{lem:tame-tensor-drop} and Corollary~\ref{cor:one-drop}.

\begin{lemma}[Conductors of the Swan-one Kloosterman tensor products]
\label{lem:local-kl-tensor-swan}
The tensor of \(\mathcal K_A\) and \(\mathcal K_B\) for nonzero
residue labels is irreducible on \(I_F^{1/3}\) of pure slope
\(1/2\) when \(A\ne B\), and has Swan conductor one when \(A=B\).
For nonzero \(A,B,C\) the triple tensor has Swan conductor three
when \(A+B+C=0\) and four otherwise.
\end{lemma}
\begin{proof}
By Lemma~\ref{lem:pure-swan-one-scalar-factors},
\(c_{\mathcal K_A}=A/T\). Thus the residue digit of
Lemma~\ref{calcs:A3.1} is exactly \(A\). That lemma gives
the distinct-label and triple-tensor conductor assertions;
its projective-inertia proof also shows that the distinct-label
tensor is irreducible already on \(I_F^{1/3}\).

For equal labels, self-duality identifies the tensor with
\(\mathcal K_A\otimes\mathcal K_A^\vee\). The same
projective-inertia calculation gives break \(1/3\) on its
three-dimensional traceless summand, while the scalar summand
is unramified. Its Swan conductor is therefore one.
\end{proof}

\begin{lemma}[Tame factors for distinct Kloosterman labels]
\label{lem:distinct-kloosterman-tame-factor}
For \(A,B\in k^\times\) with \(A\ne B\), and every tame
quasi-character \(\mu\) of \(F^\times\),
\[
 \eps_F(s,(\mathcal K_A\otimes\mathcal K_B)\mu,\psi_F)
   =q^{2(1/2-s)}\mu((A+B)^2/T^2)^{-1}.
\]
The Euler factor and its dual are one.
\end{lemma}
\begin{proof}
Lemma~\ref{lem:local-kl-tensor-swan} gives pure slope \(1/2\)
and Swan conductor two, so the Euler factors are trivial.
For the trivial character, Proposition~\ref{prop:inverse-central-phase}
gives the central factor one, since both quadratic determinants are one.
Take \(V=\mathcal K_A\otimes\mathcal K_B\),
\(Q=\mathcal K_{A+B}\). The terminal action on each quadratic
factor is scalar, hence also on \(V\). The triple Swan is
\(3<4\) by Lemma~\ref{lem:local-kl-tensor-swan}, and \(Q\) is
self-dual. Its quadratic type has coefficient of determinant
\((A+B)/T\). The standard functional equation on its ordinary
coset gives \(D_Q(\mu)=\mu((A+B)/T)^{-1}\), since the other
determinants differ by principal units. By
Lemma~\ref{lem:tame-tensor-drop},
\begin{equation*}
 D_V(\mu)=\mu((A+B)^2/T^2)^{-1}.
\end{equation*}
The logarithmic exponent is two, proving the formula.
\end{proof}

\begin{lemma}[Pairs of Swan-one quadratic representations]
\label{lem:local-two-swan-one-pair}
The Rankin--Selberg and Weil local factors agree for two scalar-minimal
quadratic representations of Swan one. Write the representations as tame
twists of the pure types \(\tau_u,\tau_v\) of
Definition~\ref{def:quadratic-swan-one-type}, let \(\mu\) be the product
of the two twisting characters, and put \(\eta=\mu|_{k^\times}\).
For the logarithmic character \(\psi_F\) the common epsilon factor is
\[
 \begin{cases}
  q^{2(1/2-s)}\mu((u+v)^2/T^2)^{-1}, & u\ne v,\\
  q^{1/2-s}\mu(T/u)q^{-1/2}G(\eta^{-2},\Psi),&
                              u=v,\quad \eta\ne1,\\
  1,&u=v,\quad \eta=1,
 \end{cases}
 \qquad G(\xi,\Psi)=\sum_{t\in k^\times}\xi(t)\Psi(t).
\]
The Euler factor is \(L(s,\mu)\) in the last case and one otherwise.
\end{lemma}
\begin{proof}
Lemma~\ref{lem:quadratic-swan-one-tame-orbits}
gives the stated tame presentations. Both sides transfer the two
twists to their product. Write \(W_u=\mathcal K_u\) for the
determinant-one parameter of Lemma~\ref{lem:rank-two-kloosterman-parameter}.

Lemma~\ref{lem:local-kl-tensor-swan} gives Swan conductor two
and pure slope \(1/2\) for distinct labels, and Swan conductor one
for equal labels. Lemma~\ref{lem:distinct-kloosterman-tame-factor} gives the first
displayed arithmetic factor.

On the representation side apply Lemma~\ref{lem:native-quadratic-resultant} over \(F\):
take \(a=t=1\), two zero linear coefficients, and constant-coefficient
difference \((u+v)T\) of valuation one. Both resultant field arguments
are the scalar \((u+v)/T\). Their field labels are the norm pullbacks
of the two given tame characters. Their product gives
\(\mu(((u+v)/T)^2)^{-1}\). Lemma~\ref{lem:native-quadratic-resultant} gives the row Fourier volume, and the additive-character change contributes the remaining factor \(q^{2(1/2-s)}\). Distinct
residues preclude equivalence up to unramified twist, giving the
asserted Euler factor.

Suppose now that \(u=v\). Irreducibility of \(W_u|_{I_F}\) and
self-duality show that the inertia invariants of \(W_u^{\otimes2}\)
form the scalar line with trivial Frobenius. After a twist of nontrivial
residue character there are no invariants: an inertia self-twist would
force \(\eta^2=1\) by determinants, whereas \(k^\times\) has odd
order. If \(\eta=1\), Proposition~\ref{prop:inverse-central-phase}
gives the untwisted central root one, since the pure quadratic type
has trivial central character. The logarithmic
epsilon exponent is then \(\Sw-\dim V^{I_F}=0\);
an unramified twist leaves that root unchanged.

For \(\eta\ne1\), write \(W_u^{\otimes2}=1\oplus A\),
\(A=\Ad^0 W_u\). Wild irreducibility gives
\(A^{P_F}=0\), and \(\Sw A=1\). Its untwisted central factor
is one by the tensor-square calculation and the trivial line.
Put \(\Psi_0(x)=(-1)^{\Tr_{k/\mathbb F_2}x}\),
\(\Psi=\Psi_0(\alpha\,\cdot)\), \(U=T/(\alpha^2 u)\).
With logarithmic character \(\psi_0\) defined by \(\Psi_0\),
the same type has coefficient \(\alpha\beta_u=1/\sqrt U\)
and trivial field label. Equivalently the change \(b=\alpha u b'\)
in Lemma~\ref{lem:rank-two-kloosterman-parameter} gives the
Fourier phase \(1/b'+b'/U\) for \(\Psi_0\).

The field automorphism squaring the residue coefficients and fixing
\(U\) preserves this parameter and \(\psi_0\). Hence for a tame
character \(\lambda\) trivial on \(U\), its variation on \(A\)
for \(\psi_0\) equals that of \(\lambda^2\). By multiplicativity
on every wild constituent, as in Lemma~\ref{lem:tame-tensor-drop},
this variation is one. The unramified exponent of \(A\) is one.
Changing from \(\psi_0\) to \(\psi_F\) therefore gives
\[
 D_A(\mu)=\mu(\alpha)^3\mu(U)=\mu(T)\eta(\alpha/u).
\]
The scalar line contributes \(q^{-1/2}G(\eta^{-1},\Psi)\)
at the centre. Squaring the summation variable for \(\Psi_0\)
gives \(G(\eta^{-2},\Psi)=\eta(\alpha)G(\eta^{-1},\Psi)\).
This proves the asserted factor, with logarithmic exponent one.

For the matching rank-two integral use Lemma~\ref{lem:native-quadratic-common-tate}
over the ground field \(F\), with \(a=1\), \(D=F[X]\), and
\(X^2=uT\). The field character is
\(\varphi=\mu\circ N_{D/F}\). The row map \(d_0+d_1X\mapsto(d_1,d_0)\)
has unit determinant and its dual pairing is \((b,d)\mapsto[X](bd)\),
also for this purely inseparable field. Thus the automorphic functional
equation is Tate's with additive character
\(d\mapsto\psi_F(T^{-1}[X]d)\), followed by the factor
\(\mu(T)^4q^{4(1/2-s)}\) restoring \(\psi_F\).
The Tate character has residue restriction \(\eta^2\).
For \(\eta\ne1\) the Fourier shell has representative \(TX\),
norm \(uT^3\), on which the additive character induces exactly \(\Psi\).
The Tate factor is
\(\mu(uT^3)^{-1}q^{-3(1/2-s)}q^{-1/2}G(\eta^{-2},\Psi)\),
giving the claimed answer. For \(\eta=1\) the additive conductor
ideal is \(\pp_D^4\), so the unramified Tate epsilon factor is
\(\mu(T)^{-4}q^{-4(1/2-s)}\). Its Euler factor is \(L(s,\mu)\)
since \(D/F\) is totally ramified and \(N_{D/F}(X)=uT\).
Equivalently, the supercuspidal Euler formula has exactly the scalar
pole: an unramified self-twist of \(\tau_u\) is trivial by its
uniformizer label. The common determinant \(\mu^4\) gives covariance
for all additive characters.
\end{proof}

\subsubsection{Comparison when leading characters agree}

\begin{proposition}[Two quadratic types with the same leading character]
\label{prop:local-quadratic-aligned-coefficients}
The arithmetic and Rankin--Selberg factors agree for two scalar-minimal
ramified quadratic types of the same odd Swan \(s=2a-1\ge3\) and
the same leading norm residue. If the ordinary characters differ in
their companion coordinates, put \(u=v_{E_1}(g_2(X_1)/T)\), where
\(X_i=T^a\beta_i\) and \(g_i\) is its quadratic polynomial.
Then \(1\le u<a\), and the common tensor Swan is \(2s-u\).
\end{proposition}
\begin{proof}
If \(u\ge a\), including \(u=\infty\), use the common presentation
of Lemma~\ref{lem:period-common-ordinary-presentation}: the inducing groups
agree and restricting the second group's character to the
first field gives its transferred label. Apply
Proposition~\ref{prop:local-quadratic-common-coefficient}.
Assume \(1\le u<a\) and put \({j_{\rm d}}=a-u\), and use
\[
 g_i(Z)=Z^2+p_i Z+n_i,\quad
 w=p_1+p_2=Tl,\quad M=n_1+n_2=Tm,\quad Q=m+lX_1.
\]
In particular \(v_{E_1}(w)\ge u+1\) and \(v_{E_1}(M)\ge u+2\).
Write \(t_i\) for the two base uniformizers on the single exceptional
component of Corollary~\ref{cor:local-quadratic-exceptional-component}.
It is a copy of each quadratic type field as an extension of
\(k_F((1/b))\). Its normalized valuation is denoted by \(v\).
Put \(t=t_1,\ X=X_1=t^{a-1}b\),
\(P=\beta_1+\beta_2=b(1/t_1+1/t_2)\), and \(\delta=(t_2-t)/t\).

For \(i=1,2\) write
\[
 G_i(Z,b)=(Z^{a-1}b)^2+p_i(Z)Z^{a-1}b+n_i(Z).
\]
We have \(G_2(t,b)=tQ\). For \(v(\delta)>0\), expansion at \(t\) gives
\[
 G_2(t(1+\delta),b)=G_2(t,b)+t\delta\,G_{2,Z}(t,b)
                         +t\,O(\delta^2).
\]
Indeed \(v((t^{a-1}b)^2)=2=v(t)\), \(v(p_2(t)X)\ge3\),
and \(n_2(t)\) has valuation two, so every term of order at
least two has the indicated bound, also for their power series.
The derivative is a unit since \(n_2'(0)\ne0\) and the remaining
terms have positive valuation. The matched leading residue gives
\(v(\delta)>0\). The equation \(G_2(t_2,b)=0\) therefore gives
\(v(\delta)=u\). Furthermore \(G_{2,Z}-G_{1,Z}\) has valuation
at least \(u\) at \(t\), by differentiating \(w(Z)Z^{a-1}b+M(Z)\).
Thus
\begin{equation}\label{eq:quadratic-exceptional-displacement}
 \delta=Q/G_{1,Z}(t,b)+O(\pp^{2u}),\qquad
 v(P)=-(s-u).
\end{equation}
The exceptional product character \(\Theta\) has ordinary coefficient
\(P\), for \(db/b\), on \(U^a\). Since \(s-u\ge a\) and \(b\)
has odd valuation, its last nonzero digit occurs at \(s-u\).
Corollary~\ref{cor:local-quadratic-exceptional-component} yields
\(2s-u\). There are no inertia invariants. If the
two Weil factors agree up to duality on inertia, an unramified twist
makes them dual: their inertia restrictions are irreducible since
their odd Swan excludes unramified induction from a quadratic
extension. We use the common presentation of this twist and its dual.
The common-coefficient conductor from
Proposition~\ref{prop:local-quadratic-common-coefficient} would
be \(s\), contrary to \(2s-u>s\).
    
The proof of Proposition~\ref{prop:two-fourier-pairing} now gives the product of the two resultant field values multiplied by one finite sum. Indeed on every nonexceptional component its
centred Tate evaluation is unchanged. On the exceptional component
the coefficient \(P\) is nonzero, and the Tate evaluation
differs from its centred value by
\begin{equation}\label{eq:quadratic-exceptional-sum}
 q^{-u/2}\sum_{h\in U^{j_{\rm d}}/U^a}
 \Theta(h)\,\Psi\Res\bigl(P(h^{-1}-1)\,db/b\bigr).
\end{equation}
For this formula use the variable \(h^{-1}\) on the centred unit
shell at \(P\) for the logarithmic differential. Translation by
\(U^a\) cuts that shell to \(U^{j_{\rm d}}\) since \(s-u+1=a+{j_{\rm d}}\);
the quotient contains \(q^u\) elements, giving the normalization
displayed. On scaling to \(db\) the Artin--Schreier and centred
additive constants cancel as in \eqref{rev-odd-eq-16-3}.
The two resultants there are nonzero, so their purely algebraic
norm identities still apply. The two unramified normalization signs
are equal, because the two tame covers of degree \(s-2\) are
isomorphic on the matched component. Their contribution to the
pair is one for every value of \(u\), and the other sign exponents
in the mixed terms are unchanged. Thus the prefactor is
\(\zeta_1(f_2(\beta_1))^{-1}\zeta_2(f_1(\beta_2))^{-1}\) with
\(f_i(Y)=N_{E_i/F}(Y+\beta_i)\), exactly the endpoint of
the equal-rank integral of Lemma~\ref{lem:period-equal-rank-angular-cells}, including its general-layer continuation, after its additive scaling.

For a cell choose \(h=h_1=1+\rho_1\), with
\[
 \rho_i=A(t_i)+B(t_i)X_i,\qquad
 h_i=1+\rho_i,\qquad X_i=t_i^{a-1}b .
\]
The coefficients satisfy \(v(A(t))\ge {j_{\rm d}},\ v(B(t))\ge {j_{\rm d}}-1\).
The difference \(\Delta\rho=\rho_1-\rho_2\) has valuation at least
\({j_{\rm d}}+u=a\), by expansion in \(\delta\). Remove the two field
values \(\zeta_1(h_1)\zeta_2(h_2)\) from the summand
\eqref{eq:quadratic-exceptional-sum}. The residue giving its additive
phase is
\[
 \Res\left\{\beta_2(\Delta\rho/h_2)\,d\log t_2+
       P\bigl(d\log h_1+(\rho_1/h_1)d\log b\bigr)\right\}.
\]
Indeed the first term is the ordinary value of \(\zeta_2\)
on \(h_1/h_2\), and \(d\log h_1\) is the reciprocity value of
the Artin--Schreier factor of \(\Theta\). All residue identities
below are in characteristic two.

For the terms linear in the pair \((A,B)\), integrate \(P\,d\rho_1\)
by parts and use \(d\beta_i=\beta_i(d\log b+d\log t_i)\). The residue
is \(\sum_i\Res\beta_i\rho_i\,d\log t_i\), hence is the residue for
the base logarithmic character of \(T^{-a}(wA+B w^2)\), by the
quadratic traces of \(X_i,X_i^2\). This identity remains valid
for a purely inseparable field, when its trace and \(dt_i\) vanish.

For the rest of the residue write \(\rho=\rho_1,\ h=h_1\), and
\(\dot\rho=t\,\partial_t(A(t)+B(t)t^{a-1}b)\) with \(b\) fixed.
The exact remaining integrand is
\[
 \beta_2\Delta\rho\,(\rho_2/h_2)d\log t_2
       +P(\rho/h)(d\rho+\rho\,d\log b).
\]
In these terms it suffices to work to first order in \(\delta\):
errors have logarithmic valuation at least
\(-s+2{j_{\rm d}}+2u=1\). More explicitly,
\(\Delta\rho=\delta\dot\rho+O(\pp^{{j_{\rm d}}+2u})\),
\(d\log t_2=d\log t+O(\pp^u)d\log b\), and
\(P=\beta_1\delta+O(\pp^{-s+2u})\). The chain rule gives
\(d\rho=\dot\rho\,d\log t+B X\,d\log b\), so the two
\(d\log t\) terms cancel and the residue becomes
\[
                  \Res P\,A\rho\,d\log b/h .
\]
By \eqref{eq:quadratic-exceptional-displacement} and the differential
identity proved in Proposition~\ref{prop:local-quadratic-common-coefficient},
\[
 P\,d\log b\equiv
  \frac{Q}{t\,G_{1,Z}(t,b)}\,db
    =t^{-a}Q\,\frac{dX}{n_1'(t)+p_1'(t)X}
 \pmod{\pp^{-s+2u}\,d\log b}.
\]
The error vanishes in this residue since \(v(A\rho)\ge2{j_{\rm d}}\).
The same coefficient-of-\(X\) residue transfer, valid also in the
inseparable case, gives the base-field exponent
\(T^{1-a}[X](QA\rho/h)\). Put \(\alpha=1+A\),
\(L=w\alpha+MB\) and \(N_i=N_{E_i/F}(\alpha+BX_i)\).
The identity \(T[X](Q/h)=L/N_1\) reduces the additive
numerator at \(T^{-a}\) to
\[
                      B w^2+A L/N_1.
\]

The automorphic angular summand in Lemma~\ref{lem:period-equal-rank-angular-cells} has the
same two labels. Its additive numerator is
\[
 w+L/N_1+B\{w n_2 B+(M+w p_2)\alpha\}/N_2
       =L/N_1+\alpha L/N_2 .
\]
The difference of the two numerators equals
\(B(w^2+\alpha L^2/(N_1N_2))\), because \(N_1+N_2=BL\).
It belongs to \(T^{a+1}\OO_F\): the part containing
\(Bw^2\) gains at least \({j_{\rm d}}\) in field valuation from
\(1+\alpha^3/(N_1N_2)\), and \(v(M^2B^3)\ge 2(u+2)+3({j_{\rm d}}-1)\).
Both bounds exceed \(2a\). Thus every cell has the same additive
phase and the same measure on the two sides. This proves the asserted
identity, including the even-conductor Tate phase.
\end{proof}

\subsection{Scalar twists of ramified pairs}

\subsubsection{Inverse central characters and separated breaks}

\begin{proposition}[Pairs with separated ramification breaks]
\label{prop:quadratic-pair-separated-breaks}
Let $\rho,\sigma$ be irreducible quadratic Weil representations of a local field of characteristic two, with unique breaks $u,v$ respectively; a tame representation has break zero. If $v>2u$, their local correspondents satisfy
\[
 \gamma(s,\pi_\rho\times\pi_\sigma,\psi)
    =\gamma(s,\rho\otimes\sigma,\psi).
\]
\end{proposition}
\begin{proof}
Scale $\psi$ to conductor $\OO_F$, using equality of determinants, and write $f=2+2u$, $L=2+2v$, $\omega=\det\rho$, $\omega'=\det\sigma$. We construct simultaneously an unramified character $\xi$ and a generic representation $\Pi_0$ of $\GL_3$ so that $\Pi_0$ and $\Pi=\pi_\rho\boxplus\xi$ have the same standard $L$-factor, central character, and restricted Whittaker newvector; the two cases below specify $\xi$ explicitly.

If $\omega$ is ramified, let $\Delta$ be the untwisted segment on two consecutive unramified norm powers with constituents $1$ and $\xi$, arranged so that $L(s,\Delta)=L(s,\xi)$ (with normalized induction, take the segment $[1,|\cdot|]$). Put $\Pi_0=\Delta\boxplus\omega$. The two blocks are disjoint. Its conductor is $1+a(\omega)\le f$, and its two cuspidal-support characters other than $\xi$ are $1,\omega$.
If $\omega$ is unramified, let $\Pi_0$ be an unramified twist of the length-three Steinberg segment and let $\xi$ denote its single Euler character. Choose its unramified twist so the product of the other two support characters equals $\omega$; this requires only a square root in $\C^\times$. Its conductor is two. In both cases write $\mu_1,\mu_2$ for these other two characters. Their product is $\omega$, and their largest break is at most $u$.

The normalized essential Whittaker functions of $\Pi$ and $\Pi_0$ have equal restrictions to the mirabolic subgroup $P_3$: their standard $L$-factors are both $L(s,\xi)$, so the explicit mirabolic formula for the essential Whittaker vector (\cite[Corollary~3.2]{Mat13}) and Iwasawa decomposition apply. Their conductors are at most $f$ and their central characters coincide with $\Omega=\omega\xi$. Their newvectors therefore agree on $P_3 Z_3 K_3(f)$, where $K_3(f)$ has the meaning in \cite[\S4.4]{JS85}.

We give the rank-three calculation of \cite[\S4.4]{JS85}
with the actual conductor \(L\). Write \(W_0\) for either newvector,
\(W'\) for a Whittaker function of \(\pi_\sigma\), and put
\[
 W(g)=\int_{F^2}W_0(g(I+zE_{12}+yE_{13}))
              \varphi(z)\varphi_1(y)\,dz\,dy.
\]
Use self-dual measures and prescribe
\[
 \widehat\varphi(t)=1_{\OO_F^\times}(t)\omega'(t),\qquad
 \varphi_1(T^{-L}d)=1_{\OO_F^\times}(d)\Omega(d)^{-1}.
\]
By the Kirillov model choose
\(W'(\diag(x,1))=1_{T^{-L}\OO_F^\times}(x)\).
The adjacent-rank functional equation with the right translate
of \(W\) by \(w_3\) compares the integrands
\[
 W(\diag(g,1)w_3)W'(g),\qquad
 W(\diag(1,g))W'(gw_2)
\]
on \(N_2\backslash\GL_2(F)\), both with weight
\(|\det g|^{s-1/2}\) after the dual substitution \(g\mapsto w_2g^{-t}w_2\).
The first integrands agree pointwise. Indeed, with
\(c_\lambda=\max(1,a(\lambda))\), Fourier support gives
\(z\in\pp^{-c_{\omega'}}\), \(\operatorname{supp}\widehat\varphi_1
\subset\pp^{L-c_\Omega}\), and
\[
 L-\max(c_\Omega,c_{\omega'})\ge1+\lceil v\rceil\ge 2+2u=f .
\]
Thus the last row \((1,z,y)\) of the translated matrix in the
first integral is \(y(y^{-1},y^{-1}z,1)\), with the first two
normalized entries in \(\pp^f\). This places the matrix in
\(P_3 Z_3 K_3(f)\).

For the second integral use
\(g=t\diag(1,h)(I+xE_{21})\) on the open chart.
The smoothing contributes
\(\widehat\varphi(t^{-1})\widehat\varphi_1(t^{-1}x)\).
Thus \(t\) is a unit and \(x\in\pp^f\). The second transform
scales by \(\Omega(t)^{-1}\), cancelling the first central
character, and the first transform cancels \(\omega'(t)\).
Right invariance removes the lower root from \(W_0\). Up to a
common positive measure constant the integral is
\[
 \int_{F^\times}W_0(\diag(1,1,h))F(h)|h|^{s+1/2}\,d^\times h,
 \qquad F(h)=V(\diag(1,h)w_2),
\]
where \(V=\int\widehat\varphi_1(x)\pi_\sigma(I+xE_{12})W'\,dx\)
in the Whittaker model. We used
\((I+xE_{21})w_2=w_2(I+xE_{12})\), so that
\(V(\diag(y,1))=\varphi_1(y)W'(\diag(y,1))\).
Here the quotient measure contributes \(|h|\) in addition to
the spectral weight, and \(F\) is compactly supported on
\(F^\times\) by supercuspidality.

Normalize unit volume to one. The rank-two functional equation
at \(z_0+1/2\), using
\(F(h)=\widetilde V(\diag(h^{-1},1))\), gives
\[
 \int F(h)\Omega(h)|h|^{z_0}\,d^\times h
  =\gamma(z_0+1/2,\pi_\sigma\otimes\Omega,\psi)
           \Omega(T)^{-L}q^{Lz_0}.
\]
Indeed the original Mellin integral uses \(V(\diag(y,1))\)
on the single shell of valuation \(-L\). The right side is a nonzero constant by rank-two correspondence:
\(\Omega\) has break at most \(u<v\), so the twist has conductor
\(L\) and trivial Euler factors. Comparing Laurent coefficients,
only the unit shell contributes after projection against \(\Omega\).
For \(d\in\OO_F^\times\) the newvector at \(\diag(1,1,hd)\)
is \(\Omega(d)\) times its value at \(\diag(1,1,h)\).
Since \(W_0(1)=1\), the two dual integrals are equal and nonzero.
Thus the rank-three gamma factors agree. Multiplicativity on the generic segments and cancellation of the common factor for $\xi$ leave
\[
 \gamma(s,\pi_\rho\times\pi_\sigma,\psi)
 =\prod_{j=1}^2\gamma(s,\mu_j\otimes\pi_\sigma,\psi).
\]
Each factor on the right satisfies the rank-two--character correspondence.

On the Weil side the virtual representation $\rho-\mu_1-\mu_2$ has dimension zero, determinant one, and largest break at most $u<v/2$. The local twisting theorem of \cite{DeligneHenniart} therefore identifies the epsilon factors after tensoring by $\sigma$. All these tensor products have the single positive break $v$ and Euler factor one, also for the duals. This proves the assertion.
\end{proof}

\subsubsection{Scalar twists of ramified quadratic pairs}

\subsubsection{Quadratic descent for dominant odd scalar characters}

For two scalar-minimal ramified quadratic types \(\tau_i\), let
\(W_i=\rec_{2,F}(\tau_i)\). For a scalar quasi-character \(\nu\), put
\[
 \mathcal R_F(\nu)=
 \frac{\eps(1/2,\tau_1\times(\tau_2\otimes(\nu\circ\det)),\psi_F)}
      {\eps(1/2,W_1\otimes W_2\otimes\nu,\psi_F)}.
\]
For the quadratic extensions \(L/F\) used below, define \(\mathcal R_L\) using
\(\tau_{i,L}=\rec_{2,L}^{-1}(W_i|_{W_L})\) and
\(\psi_L=\psi_F\circ\Tr_{L/F}\).

\begin{lemma}[Quadratic descent for dominant odd scalar characters]
\label{lem:quadratic-scalar-as-descent}
Suppose the odd Swans \(s_i\) of \(\tau_i\) are unequal, or they
are equal and the leading residues of
Proposition~\ref{prop:local-quadratic-fourier-pair} are distinct.
Put \(\alpha=\max(s_1,s_2)/2\). Let \(\phi\) have odd Swan conductor
\(h\), with \(\alpha<h<\min(s_1,s_2)\). There is a quadratic character \(\chi\)
of Swan \(h\), with \(\chi(T)=1\), such that
\(\eta=\phi/\chi\) has Swan \(m<h\). If \(m<\alpha\), then
\(\mathcal R_F(\phi)=1\). If \(m>\alpha\), and \(L/F\) corresponds
to \(\chi\), then
\[
 \mathcal R_F(\phi)=
 \frac{\mathcal R_L(\eta\circ N_{L/F})}{\mathcal R_F(\eta)}.
\]
The restricted quadratic types have the same odd Swans \(s_i\)
and retain the distinctness condition, and
\(\Sw(\eta\circ N_{L/F})=m\).
Thus both ratios on the right concern strictly smaller scalar Swan.
\end{lemma}
\begin{proof}
We work first with unitary data at the centre. All field labels below
include their uniformizer values. Let \(E_i,\beta_i,\zeta_i\) be the
type fields, ordinary coefficients, and full field characters of
\(\tau_i\). Write
\(\psi_F(x)=\Psi\Res_F(x\,dT/T)\).
The inequalities in the statement imply \(s_i\ge5\), so both
Fourier blocks have positive inverse slope and odd tame degree
\(d_i=s_i-2\). We use their arithmetic normalization from
Lemmas~\ref{lem:even-rank-fourier-normalization}
and~\ref{lem:quadratic-fourier-normalization}.

\noindent\proofstep{1}{Restriction by a quadratic character}\hypertarget{proofstep:1193254}{} 
First let \(\chi\) be quadratic of Swan \(h>\alpha\).
Write the given residue character as
\(\Psi_{\rm abs}(\kappa x)\). Replacing each \(b_i,\beta_i\) by
\(\kappa b_i,\kappa\beta_i\) gives the identical inducing character
and Fourier kernel with \(\Psi_{\rm abs}\). The normalizing sign
is unchanged and the physical epsilon factors transform by the
matching determinants. We may therefore use
\(\Psi(x^2)=\Psi(x)\) while retaining the fixed physical uniformizer
\(T\).

Multiply \(\chi\) by the unramified quadratic character if necessary
to arrange \(\chi(T)=1\). Restoring this character has no effect on
the pair factor, whose logarithmic exponent is \(4h\).
For the resulting quadratic extension \(L/F\), local reciprocity
provides a uniformizer \(z\) with \(N_{L/F}z=T\). Write
\[
 T=T_L(z),\qquad z^2+p(T)z+T=0,\qquad v_F(p)=(h+1)/2.
\]
The different exponent is \(v_L(p(T))=h+1\), and \(z/p(T)\)
satisfies the Artin--Schreier equation with right side
\(a=T/p(T)^2\). We distinguish this physical map from the auxiliary
purely inseparable map \(T=z^2\) whenever norms or differentials
are used.

Put
\[
 \begin{gathered}
 Q(z)=z^2/T_L(z)-1,\qquad E(z)=1/T_L(z)-z^{-2},\\
 {D_Q}(z)=zQ'(z)=z^3E'(z)=z^3T_L'(z)/T_L(z)^2 .
 \end{gathered}
\]
Here \(Q\) and \({D_Q}\) both have valuation \(h\), and both are
\(p(z^2)/z\) times a unit in \(1+z^h k[[z]]\). In fact
\(T_L/z^2=1+p(T_L)/z\) and \(T_L'=p(T_L)/(1+zp'(T_L))\).
Consequently
\begin{equation}\label{eq:quadratic-as-coefficients}
 c=1/{D_Q}(z)^2\in k((z^2))=F,\quad c-a\in O_F,\qquad
 C'=z/p(z^2),\quad C'-Q/{D_Q}^2\in O_L .
\end{equation}
For \({\rm AS}(a)\) and \(dT/T\), \(T a'(T)=a(T)\); hence \(c\)
is a legitimate ordinary coefficient. Write
\(D=zT_L'(z)/T_L(z)\), so that \(dT_L/T_L=D\,dz/z\).
Then \(D^2 c=T_L(z)^2/z^4\) is a principal unit of depth at least
\(h\) in the old \(F=k((z^2))\).

We give the single-block calculation also for the quartic application
in \S\ref{rev-odd-as-descent}. In these calculations \(n_i\) is the
rank of the normalized odd Fourier block, \(2\) here and \(2\) or
\(4\) in that application. We require \(s_i\) odd and
\(1<s_i/n_i<h\). Thus \(d=s_i-n_i\) is positive and odd,
\((d,s_i)=1\), and \(v_u(t)=n_i\).

To normalize the restriction of one odd block, use \(u\), \(b=\ell u^{-d}\), \(t=t(u)\),
\(\beta=b/t\), \(\zeta,\theta=\zeta\,{\rm AS}(-\beta)\), with
\(d=s_i-n_i\). Put \(u=v^2\), \(B(v)=\sqrt{b(v^2)}\),
\(z_0(v)=\sqrt{t(v^2)}\), \(\beta_0=B/z_0\).
These square roots of series are in \(k((v))\) by perfection.
The new formal type field over \(k((z))\) has base parameter \(z=z_0(v)\).
For old field characters at \(u=0\), the superscript \(\flat\) denotes
pullback through \(u=v^2\), equivalently composition with the
radicial norm \(x\mapsto x^2\). Then the restriction through the
map \(T=T_L(z)\) is the odd block with
\begin{equation}\label{eq:quadratic-as-restricted}
 \beta'=\beta_0+\beta_0^2 {D_Q}(z_0),\quad b'=z_0\beta',\qquad
 \zeta'=\zeta^\flat\,{\rm AS}(\beta_0^2 Q(z_0)).
\end{equation}
The correction to \(\beta_0\) has strictly lower pole, since \(n_i h>s_i\).
The leading degree of \(b'\) remains \(d\), prime to the characteristic.

In the forward kernel after \(u=v^2\),
Artin--Schreier reduction of \(B(v)^2/z^2\) gives \(B(v)/z\);
the pullback of that kernel is
\[
 \theta^\flat(v)\,{\rm AS}\big(B(v)/z+B(v)^2E(z)\big).
\]
Perform the inverse Fourier step at \(b'(t)\) on a second copy \(v=t\)
of the trait. Its phase is
\((B(v)-b'(t))/z+B(v)^2E(z)\). At \(v=t,z=z_0(t)\) the centre is
\(\theta^\flat {\rm AS}\big(B^2(E+z_0 E')\big)\). The \(z\)-linear
term vanishes exactly because \(b'=B+B^2 z_0^2 E'\).
For the affine chart put \(v=t(1+t^H y)\),
\(1/z=z_0(t)^{-1}(1+t^K w)\), with \(H+K=s_i,\ 2H>s_i,\)
\(2K>2s_i-n_i h\), and \(H,K>0\). For example, choose dyadic
\(0<\epsilon<\min(s_i/2,(n_i h-s_i)/2)\), put
\(H=s_i/2+\epsilon\), \(K=s_i/2-\epsilon\), and clear denominators
by a radicial change. The relative
variation of \(B(v)^2\) starts in degree \(2H\). The \(E\)-term and
the correction \(B-b'\) have pole at most \(2s_i-n_i h<s_i\).
Thus their terms quadratic in either chart variable, including mixed
corrections, vanish on the special fibre. The remaining two linear
terms in \(y\) cancel by the ordinary law for \(\theta^\flat\),
whose coefficient is \(\beta_0\,dB/B\) by semilinear transport and
the absolute-trace convention. The preceding exact \(z\)-derivative
cancels the \(w\) term. The special affine plane is precisely the
nontrivial hyperbolic Artin--Schreier sheaf
\({\rm AS}(\overline{t^{s_i}\beta_0}\,yw)\) of Lemma~\ref{rev-odd-chart}, which splits off its arithmetic Tate line \((-1)\).

These local calculations can be globalized without assuming convergence
of the defining formal series on an affine line. Replace \(T_L(z)\)
inside the generic Fourier kernel by a rational polynomial jet to
arbitrarily high order. It gives the same local Weil pullback:
after removing an unramified scalar, choose a finite Galois extension
trivializing the given local representation. Under sufficiently close
parameter maps, a primitive integral separable equation has exactly
one root near each of its previous roots by Hensel's lemma, equivariantly
for the local Weil group.

The same matching commutes with each Galois
automorphism, since its action on a primitive element is a polynomial
in that element. Thus the labelled finite Galois actions agree. This
argument applies also to the finitely many tame constituents. In the
inverse Fourier chart the resulting centres \(b'_N,\theta'_N\) converge
to the displayed formal centres, with \(\theta'_N=\theta'\) once the
additive error has positive valuation. The two tame maps \(t\mapsto
b'_N,b'\) differ by an arbitrarily deep relative unit; taking the unique
nearby \(d\)-th root identifies their induced characters, since a fixed
finite-character sheaf is unchanged by a sufficiently high-order
parameter automorphism, by uniqueness in Hensel's lemma.

On a rational
globalization, poles other than \(z=0\) are finite physical
\(X'=1/z\) points and contribute only slopes at most one to the
inverse local block at \(b'=\infty\). The auxiliary tame block of the
initial forward Fourier transform remains tame under restriction and
has no inverse slope greater than one at that end. The restricted
wild block has original slope \(s_i/n_i\) because the quadratic
Herbrand function is the identity up to its unique break \(h\). On those upper groups restriction has the same image on the block: an element outside \(W_L\) at the deeper break \(h\) acts trivially on the original block and can be used to adjust each coset representative.
Its inverse block therefore has rank \(d\) and slope \(s_i/d\).
The induced centre has the same slope and rank; as \((s_i,d)=1\),
the nonzero map from the split affine line has full rank. Fourier
inversion cancels the Tate twist of the affine line. Finally the
unitary normalizing sign \(-\delta_d\) in
Lemma~\ref{lem:even-rank-fourier-normalization} is precisely the
original sign: the residue field and odd degree \(d\) are unchanged.
The Tate line and the cancellation with Fourier inversion include
arithmetic Frobenius, so no unramified character is left undetermined.

Multiplying the inverse centre character by \({\rm AS}(+\beta')\)
gives \eqref{eq:quadratic-as-restricted}, using \({\rm AS}(\beta_0^2)={\rm AS}(\beta_0)\).
The new label is ordinary on \(U^{(s_i+1)/2}\):
the old radicial label has coefficient \(\beta_0\) for \(dz_0/z_0\);
integration by parts for the new AS term adds
\(z_0\beta_0^2 Q'(z_0)=\beta_0^2 {D_Q}(z_0)\). Its nonlinear logarithmic
terms have positive residue depth, since the correction's pole is
strictly less than \(s_i\).

For \(n_i=2\) the full label and this ordinary law define the minimal quadratic
character type over \(L\). Lemma~\ref{lem:quadratic-fourier-normalization}
identifies its parameter with \(W_i|_{W_L}\). Its Swan remains \(s_i\).
The corrections have smaller pole and coefficientwise Frobenius
preserves distinct leading residues. Thus
Proposition~\ref{prop:local-quadratic-fourier-pair} supplies the
untwisted tensor factor over \(L\), as it does over \(F\).

\noindent\proofstep{2}{The two field norms and the residue cancellation}\hypertarget{proofstep:1201467}{} 

We again allow \(n_i\in\{2,4\}\), \(j\ne i\), assuming the
untwisted tensor formula on both sides and no cancellation of
the leading terms in the sum of the two coefficients. Put
\([E_i:F]=[E_i':L]=n_i\), where \(E_i'\) is the field in
\eqref{eq:quadratic-as-restricted}. To transfer the two field labels algebraically, use \eqref{eq:quadratic-as-restricted} for \(i=1,2\), writing \(x_i=\beta_{0,i}\),
\(x=x_1+x_2\), \(S=1+{D_Q}x\) in
\(\mathcal B'=E'_1\otimes_{k((z))}E'_2\).
This tensor uses \(z=z_{0,i}\). Then
\(\beta'_1+\beta'_2=x S\). Under the coefficientwise Frobenius
isomorphism of étale or nonreduced multiplication algebras
\(\mathcal B'\simeq\mathcal B=E_1\otimes_F E_2\) (send \(v_i\)
to \(u_i\), coefficients to their squares, \(z\) to \(T\)),
\(x\) maps to \(\gamma=\beta_1+\beta_2\) and \(S\) to
\(1+\gamma/c\). This semilinear isomorphism is not the potentially
noninjective absolute Frobenius endomorphism of a nonreduced tensor
algebra; it commutes with multiplication determinants. After the
radicial coordinate inclusions, on each individual field its value
is indeed the ordinary square, as required for \(\zeta_i^\flat\).

The ratio of the radicial-label terms of the tensor formula over \(L\)
and \(F\) consequently has denominators
\(\prod_i\zeta_i(N_{\mathcal B/E_i}(1+\gamma/c))\).
The additive-character transport \(dT_L/T_L=D\,dz/z\) also contributes
\(\prod_i\zeta_i(D^2)^{n_j}\), using the determinants of the new
blocks; the AS part of their determinant disappears at the even power \(n_j\). Since \(D^2c\in U_F^h\) and each old determinant has break
at most \(s_i/n_i<h\), these factors exactly cancel the powers of
\(c\) which normalize the two resultants. The remaining field factors
are therefore \(\prod_i\zeta_i(N_{\mathcal B/E_i}(c+\gamma))^{-1}\).

It remains to compute the two AS corrections to these denominators.
Combined, their exponent after the residue-field traces is
\({\rm Res}\,x^2 Q\,d\log(xS)\).
The additional scalar in the target is
\(\chi(N_{\mathcal B/F}(1+\gamma/c))\). Since the norm of \(S\)
transports under semilinear Frobenius to that of \(1+\gamma/c\),
its evaluation equals the pulled-back character
\({\rm AS}(a(z^2))={\rm AS}(C')\) at \(N_{\mathcal B'/k((z))}S\).
Thus its exponent is \({\rm Res}\,C'\,d\log S\). By \eqref{eq:quadratic-as-coefficients} one may
replace \(C'\) by \(Q/{D_Q}^2\), since \(S\) is principal: \(v_z({D_Q})=h\)
and every conjugate of either \(x_i\) has pole \(s_i/n_i<h\).
The difference of exponents is the residue of
\[
 Qx\,dx+(Qx^2+Q/{D_Q}^2)d\log(1+{D_Q}x)
       =(Q/{D_Q})\,dx+(Q/{D_Q}^2)x\,d{D_Q}+(Q/{D_Q})x^2\,d{D_Q} .
\]
Every term is additive in \(x=x_1+x_2\). The sum of all its traced
residues is zero because each one-field form is repeated with total
degree \(n_j\), which is even.

Precisely, in a nonreduced tensor take its field components \(M_l\)
after reduction with local Artinian lengths \(m_l\). Multiplication
determinants are products of norms to powers \(m_l\). For a
multiplicative AS factor, norm pullback gives the restriction of the AS
character to \(M_l\); this holds for radicial norms, by Frobenius, as
well as separable ones. Thus the preceding expression means the sum
of the residues on \(M_l\), each weighted by \(m_l\) and traced to
\(k\). For the pullback of a form on \(E_i'\), its residue on \(M_l\)
is the original residue times the ramification index; after trace and
length the total multiplier is \(\sum_l m_l[M_l:E_i']=n_j\).
This identity also holds if the pulled-back form becomes zero in a
purely inseparable extension. It proves the cancellation without
separability assumptions.

Returning to the quadratic pair, \(\Ind_{W_L}^{W_F}1=1\oplus\chi\).
Write \(\lambda_{L/F}(\psi_F)\) for its induction constant.
The quadratic functional equation gives
\(\lambda_{L/F}(\psi_F)^2=\chi(-1)=1\) in characteristic two;
in particular its fourth power is one. Divide the epsilon factor
over \(L\), for the trace-pulled \(dT/T\), by the known untwisted
rank-four tensor factor over \(F\). The field and AS calculations give
\begin{equation}
 \eps_F(1/2,W_1\otimes W_2\otimes\chi,dT/T)
 =\left(\prod_{i=1}^2
   \zeta_i(N_{\mathcal B/E_i}(c+\gamma))^{-1}\right)
   \chi(N_{\mathcal B/F}(1+\gamma/c))^{-1},
 \qquad \gamma=\beta_1+\beta_2.
 \label{eq:quadratic-as-phase}
\end{equation}
For a quadratic character,
\(\eps_F(\chi)^4=\chi(c)^4=1\), where \(\eps_F(\chi)\) denotes
its central unitary epsilon factor for \(\psi_F\).
Lemma~\ref{lem:native-quadratic-high-scalar}, followed by the
rank-two scalar formula of Lemma~\ref{lem:quadratic-high-scalar-gj},
gives exactly the same analytic factor: the two polynomial
arguments are the two norms of \(c+\beta_1+\beta_2\), and their
common norm is the determinant on the four-dimensional algebra
\(\mathcal B\). The scalar factor occurs to the fourth power and
the additive factor of the quadratic standard formula occurs
squared. The logarithmic exponent on both sides is \(4h\).
This proves comparison for quadratic scalar characters of Swan \(h\).

\noindent\proofstep{3}{Quadratic reduction of an odd scalar}\hypertarget{proofstep:1206578}{} 
Given \(\phi\) of odd Swan \(h\), choose an Artin--Schreier
quadratic \(\chi\) inducing its top graded character. Such a
character exists because the top exponent is odd. Choose its
unramified part so that \(\chi(T)=1\), and keep the resulting
norm uniformizer \(z\) with \(N_{L/F}z=T\). Then
\(\eta=\phi/\chi\) has Swan \(m<h\), with its full compensating
unramified value retained. If \(m<\alpha\), transfer \(\eta\) to the
quadratic block of slope \(\alpha\), using
Lemma~\ref{lem:quadratic-fourier-normalization}. Its ordinary
coefficient changes by a term of smaller pole, its full label
changes by the norm pullback of \(\eta\), and its Swan and the
pair's distinctness condition are unchanged. The quadratic case
just proved for this shifted pair proves \(\mathcal R_F(\phi)=1\).
There is no case \(m=\alpha\), since \(\alpha\) is a half-integer.

Suppose \(m>\alpha\). For any dominant scalar \(\nu\) with ordinary
coefficient \(d\), define
\[
 \mathcal E_F(\nu)=\eps_F(\nu)^4
 \left(\prod_{i=1}^2
   \zeta_i(N_{\mathcal B/E_i}(d+\gamma))^{-1}\right)
 \nu(N_{\mathcal B/F}(1+\gamma/d))^{-1}.
\]
The two rank-two analytic formulas just cited identify this with
the central analytic pair factor, retaining the scalar Gauss factor.

We check the freedom in choosing coefficients before using the
norm pullback. The calculation works for totally ramified degrees
\((n_1,n_2)=(2,2)\) or \((4,2)\), with \(m=\Sw\nu>\max_i(s_i/n_i)\)
and the corresponding scalar power \(n_1n_2\).
Keep the fields, labels and matrix characters fixed. Write \(v(T)=1\)
and change \(\beta_i,d\) by \(\delta_i,u\), respectively. Then
\[
 v(\delta_i)\ge(1-s_i)/(2n_i),\qquad v(u)\ge-\lfloor m/2\rfloor .
\]
Indeed the trace annihilator of the matrix radical power at
\(j_i=(s_i+1)/2\) is the power at \(1-j_i\), by pairing
opposite entries in a chain basis. Its intersection with \(E_i\)
gives the first bound. The second is scalar duality.
On every geometric factor of \(\mathcal B\), put
\[
 Y=(\delta_1+\delta_2+u)/(d+\gamma),\qquad
 Y'=(1+Y)/(1+u/d)-1 .
\]
Then \(v(Y)\ge m/2\), but \(v(Y-u/d)>m/2\), since
\(v(\gamma)>-m\). Hence \(v(Y')>m/2\) and
\(v(Y'-(Y-u/d))>m\). The relative norm of \(1+Y\) to
\(E_i\) is in \(U_{E_i}^{j_i}\) and its terms of degree at least
two have valuation at least \(m>s_i/n_i\). The ground norm of
\(1+Y'\) is in the scalar ordinary subgroup with nonlinear terms
of valuation strictly greater than \(m\). These estimates count
the roots with their lengths. The three inverse character ratios
therefore have combined additive argument
\[
 -\Tr_{\mathcal B/F}\bigl(\gamma Y+d(Y-u/d)\bigr)
   =-\Tr_{\mathcal B/F}(\delta_1+\delta_2)=0,
\]
as each summand is repeated an even number of times. Dividing by
\(1+u/d\) before linearizing the scalar norm is essential at even
\(m\).

Define \(\mathcal E_L\) using the transformed
field data in \eqref{eq:quadratic-as-restricted}. We first use the
logarithmic character in \(z\), then transport to
\(\psi_L=\psi_F\circ\Tr_{L/F}\), that is, to
\(dT_L/T_L=D\,dz/z\). We prove
\begin{equation}
 \mathcal E_L(\eta\circ N_{L/F})
       =\mathcal E_F(\eta)\mathcal E_F(\eta\chi).
 \label{eq:quadratic-as-induction}
\end{equation}
Choose \(c,D_Q,Q,C'\) as in
\eqref{eq:quadratic-as-coefficients}, and let \(d\) be an ordinary
coefficient of \(\eta\). Then \(d+c\) is an ordinary coefficient
of \(\eta\chi\): at the ordinary depth for \(h\), both characters
are additive and \(v_F(d)>v_F(c)=-h\).
The full norm pullback and its ordinary coefficient for \(dz/z\) are
\begin{equation}
 \eta\circ N_{L/F}=\eta^\flat\AS(d(z^2)Q(z)),
 \qquad l=\sqrt{d(z^2)},\qquad d_L=l+D_Ql^2.
 \label{eq:quadratic-as-scalar-pullback}
\end{equation}
Here \(\eta^\flat\) is composition with the radicial norm, and
\(d_L\) is the ordinary coefficient after the physical restriction.
We verify the character identity on all of \(L^\times\), not just
its ordinary subgroup. Work over every constant extension and
let \(v\) denote a residue constant for this calculation.

On \(1+vz\)
the ratio of the norm and the radicial norm is
\(1+vp(T)/(1+v^2T)\), since \(z+\bar z=p(T)\) and \(z\bar z=T\).
Its depth is at least \((h+1)/2>m/2\). Hence its value under \(\eta\)
is obtained by applying the residue character to the constant coefficient
of \(d(T)vp(T)/(1+v^2T)\). For the proposed Artin--Schreier term the
exponent is the residue of \(d(z^2)Q(z)v\,dz/(1+vz)\). Replace
\(Q\) by \(p(z^2)/z\): the error has depth at least \(2h-2m>0\).
Taking the even powers in \(1/(1+vz)\) gives exactly the same constant
coefficient. Norms of linear units over constant extensions generate
the polynomial principal units, which are dense; this proves the
identity on principal units. Both norm maps send \(z\) to \(T\).
The new Artin--Schreier term on \(z\) has zero constant coefficient
since \(d(z^2)p(z^2)/z\) has only odd exponents. Both sides also agree
on constants. Radicial transport gives ordinary coefficient \(l\);
integrating the lower Artin--Schreier term by parts adds \({D_Q}l^2\).

Set \(w=x+l\). Then the new total centre is
\(d_L+\beta_1'+\beta_2'=w(1+{D_Q}w)\).
The two radicial type labels give the old denominators at \(d+\gamma\)
and \(1+(d+\gamma)/c\), since these are the two factors obtained after
semilinear squaring. The determinant change by \(D\) cancels
the uniform scalar normalizations by \(c^{2}\): for source \(i\)
the old norm at \(1+(d+\gamma)/c\) is that at \(c+d+\gamma\)
divided by \(c^{2}\), so its inverse label acquires
\(\zeta_i(c)^{2}\). Multiplication by \(\zeta_i(D^2)^{2}\)
cancels it because \(\zeta_i(cD^2)=1\). Dividing by
\(\eps_L(\eta_L)^4\) removes the extra scalar determinant
\(\eta_L(D)^4\), where \(\eta_L=\eta\circ N_{L/F}\).
The radicial part of \(\eta_L\) evaluated on the new normalized centre
\(w(1+{D_Q}w)/(l(1+{D_Q}l))\) gives \(\eta\) on the norm of
\((1+\gamma/d)(1+\gamma/(c+d))\), exactly the two old normalized
scalar factors. The additional \({\rm AS}(dQ)\) supplies \(l^2 Q\)
to the \(x^2 Q\) in \eqref{eq:quadratic-as-phase}, giving \(w^2 Q\,d\log(w(1+{D_Q}w))\):
its scalar denominator is repeated four times.

On the other side
\(\chi(N_{\mathcal B/F}(1+\gamma/(c+d)))\) is \({\rm AS}(C')\) at the norm
of \(1+{D_Q}w\), since the extra constant is a fourth power. The
residue cancellation above now applies to \(w=x_1+x_2+l\).
The term from \(l\) is repeated in total degree four. It vanishes
along with the two previously treated single-field terms. The scalar phases for \(\eta\) and \(\eta\chi\) retain their values at both conductors. The scalar
arguments divided by \(d\) and \(c+d\) above account separately for
all appearances of \(\eta(d)^4,\eta(c+d)^4\) when the norms are
expanded. Only the fourth power evaluated by the auxiliary quadratic
\(\chi\) vanishes. Lastly, scalar induction gives
\(\eps_F(\eta)\eps_F(\eta\chi)
=\lambda_{L/F}(\psi_F)\eps_L(\eta_L,\psi_L)\).
Raising to the fourth power, with \(\lambda_{L/F}(\psi_F)^4=1\),
the scalar Gauss terms satisfy
\(\eps_L(\eta_L,\psi_L)^4=\eps_F(\eta)^4
\eps_F(\eta\chi)^4\) by ordinary induction. This proves \eqref{eq:quadratic-as-induction}.
The projection formula and the induction law of
Lemma~\ref{lem:local-factor-covariance} give the same factorization
for the Weil epsilon factors, since their induction constant is
also raised to the tensor rank four. Dividing the two identities
proves the asserted formula for \(\mathcal R_F(\phi)\).

The character \(\eta_L=\eta\circ N_{L/F}\) has Swan \(m\):
\(m<h\), so the quadratic Herbrand function is the identity on
its break. The restricted pair has the same Swans and leading
residue condition by the explicit construction above. Both new
comparisons therefore have scalar Swan \(m<h\). All identities
retain tame and unramified character values. For nonunitary
quasi-characters, restore their unramified absolute-value parts;
the common logarithmic exponent \(4h\), and the corresponding
exponents at the lower Swans, give identical factors on both sides.
The same covariance restores every spectral parameter and
nontrivial additive character.
\end{proof}

\begin{proposition}[Scalar translates of two ramified quadratic types]
\label{prop:local-quadratic-dominant-scalar}
Let the two scalar-minimal quadratic types have odd Swans \(s_i\),
let \(v=\max(s_1,s_2)/2\), and let \(\chi\) have Swan \(h>v\).
In the range \(h\le\min(s_1,s_2)\), the factors of
\(\tau_1\times(\tau_2\otimes(\chi\circ\det))\) agree with those of
\(W_1\otimes W_2\otimes\chi\) provided at least one of the following conditions holds.
\begin{enumerate}
\item \(h\) is even or \(h=\min(s_1,s_2)\);
\item \(s_1\ne s_2\), or \(s_1=s_2\) and the residues \(c_i\) of
Proposition~\ref{prop:local-quadratic-fourier-pair} differ;
\end{enumerate}
\end{proposition}
\begin{proof}
We work at the centre with unitary phases. Put
\(\mathcal B=E_1\otimes_F E_2\), \(\gamma=\beta_1+\beta_2\),
write \(F_i(Y)=N_{E_i/F}(Y+\beta_i)\),
and let \(C\) be an ordinary coefficient of \(\chi\).
We apply Lemma~\ref{lem:native-quadratic-high-scalar} over the base field of the two quadratic types. The source scaling there is
\(\diag(1,T^{h-(s_1+1)/2})\), which is integral
since \(h>s_1/2\). The quadratic companion for
\(C+\beta_2\) is the scalar-leading companion used there.
Its projected vector retains the middle digit, the field
value and the nonzero quotient volume. Substitution of Lemma~\ref{lem:quadratic-high-scalar-gj}, whose additive factor
\(\psi_F(\Tr\beta_2)\) is squared, gives the phase
\begin{equation}\label{eq:local-quadratic-high-predictor}
 \eps_F(\chi)^4
 \prod_{i=1}^2\zeta_i\bigl(N_{\mathcal B/E_i}(C+\gamma)\bigr)^{-1}
 \chi\bigl(N_{\mathcal B/F}(1+\gamma/C)\bigr)^{-1}.
\end{equation}
The same integral gives logarithmic exponent \(4h\). The Weil
tensor has pure slope \(h\), and the two supercuspidal inertia
types on the analytic side have different breaks after the twist.

Suppose first that \(v<h<\min(s_1,s_2)\) is even. In particular
\(s_i\ge3\). Transfer tame and unramified scalar parts to one
field label; take the absolute-trace \(\Psi\) and assume
\(\chi(T)=1\) and \(\chi|_{k^\times}=1\).
Put \(e_i=s_i-2\), \(L=h-1\), and use the Fourier data
\[
 \begin{gathered}
 E_i=k((u_i)),\quad t_i=T_i(u_i),\quad
 b_i=\ell_i u_i^{-e_i}=t_i\beta_i,\quad
 \theta_i=\zeta_i\AS(-\beta_i),\\
 \widehat{\mathcal R}_i|_\infty=\nu_iW_i\oplus K_i,\quad
 R_i=\mathcal R_i|_\infty,\quad D_i^{\rm tame}=\mathcal R_i|_0
 \end{gathered}
\]
from Lemma~\ref{lem:even-rank-fourier-normalization}.
Write \(a_i=(t_i/u_i^2)|_{u_i=0}\),
\(\mathfrak c_i=a_i^{e_i}\ell_i^2\),
\(U_i=\det W_i(T)=\zeta_i(t_i)\), and
\(\alpha_i=\zeta_i|_{k^\times}\). Write
\(\chi_{t_i}=\chi\circ N_{E_i/F}\) for the pullback through
the original \(t_i\)-coordinate.

We use the canonical coefficient \(C(z)=\sum_{h/2<j\le h}c_jz^{-j}\),
and set
\[
 B(z)=zC(z),\qquad \mathcal D(z)=zB'(z)/B(z),\qquad
 \eta=\chi_z\AS(C(z)).
\]
By Lemma~\ref{lem:even-scalar-fourier-input}, the wild transform
of \(\chi\) is \(\Ind_{K/B}(g_\chi\eta)\),
where \(K=k((z))\) maps to \(B=k((b^{-1}))\) by \(b=B(z)\),
and \(g_\chi\) has phase \(-G^{(-1)^{h/2-1}}\).
We apply Lemma~\ref{lem:even-scalar-fourier-transport} to the first
block; its transformed type has coefficient and full label
\(\beta'_1,\zeta'_1\) given by \eqref{rev-odd-eq-20-1}.
The proof of that lemma retains the rank-two midpoint plane
\(\AS(C_0(YW+Y^2))\), whose integration in \(W\)
is the arithmetic Tate line.

For a tame component split off its unramified part. Over the unramified factor the normalization in Lemma~\ref{lem:even-rank-fourier-normalization} changes the norm-pulled field label by an unramified sign. Lemma~\ref{rev-odd-pullback-sign} gives the pullback on the remaining totally tame field. The sign occurs below on arguments of even valuation.

On the common tame trait, form \(M=K\otimes_{B}E_2\) via \(B(z)=b_2\), and, for full-field
endpoint norms, \(\mathcal A=E_1\otimes_{k((1/b_2))}E_2\) with
\(b_2=B(t_1)+b_1=B(t')\). Thus over each component of \(M\),
\(\mathcal A\) is the quadratic type compositum just considered.
Writing \(f=e_2,\ g=(f,L)\), the ramification degrees of a component
over \(K,E_2\) are \(f/g,L/g\); its residue degree can exceed one,
and their residue degrees sum to \(g\). Choose its logarithmic
differential \(dz/z=dw/w\) by tame extraction; always include the
residue-field trace.

The scalar character \(\Lambda=\eta(z)\theta_2\) (both factors
pulled to the component) has odd Swan \(s_2L/g\). Indeed its two
component Swans are \(hf/g,s_2L/g\), the second being greater since
\(2h>s_2\). It dominates the pulled quadratic, whose slope is
\((s_1/2)f/g<hf/g<s_2L/g\). Its ordinary coefficient for \(dz/z\)
is \(H=\mathcal D(z)(\beta_2+C(z))\); the linear tame norm and trace identities give this coefficient. On the component the combined centre is
\[
 \beta'_1+H=\mathcal D(z)P_0,\qquad
 P_0=b_2(1/t_1+1/t_2).
\]
We apply Lemma~\ref{lem:quadratic-high-scalar-gj} over this component,
using Lemma~\ref{lem:quadratic-fourier-normalization} to identify
its rank-two block. Since \(\Sw\Lambda\) is odd,
the centred Tate formula gives
\(\eps(\Lambda)^2=\Lambda(H)^{-2}\).
The scalar field-value denominator in the standard formula cancels
this square. Its logarithmic epsilon factor is therefore
\[
 (\zeta'_1\Lambda)(\mathcal D P_0)^{-1}
           \Psi\Res\beta'_1\,dz/z,
\]
with norms and traces to the component understood. The tame
base-change sign is evaluated on an element of even type valuation
\(-2\Sw\Lambda\), and hence contributes one.

To return to \(db=B(z)\mathcal D(z)\,dz/z\), the required determinant is the product label \(\zeta'_1\Lambda\) evaluated
on \(B(z)\mathcal D(z)\), again with the norm convention. Direct
substitution in \eqref{rev-odd-eq-20-1} gives, on \(\mathcal A\),
\[
       \zeta'_1\,\Lambda=(\zeta_1\chi_{t_1})\zeta_2\,{\rm AS}(P_0).
\]
The AS value of \(P_0\) on itself is one, and its value on \(b_2\)
adds \({\rm Res}\,P_0\,db_2/b_2\).
Together with the displayed standard additive term this leaves
\({\rm Res}(\beta_2+C(z))\,db_2/b_2\), which descends to \(M\)
and is repeated in degree two. Its traced sum is zero;
in an inseparable component the residue pullback is multiplied
by the same even ramification index. All induction constants for the odd tame
components at \(db\) are one by the tame-induction calculation in
Lemma~\ref{lem:even-rank-fourier-normalization}, including the unramified
residue steps. On each component \(db\) has order
\(-fL/g-1\) by the tame different, so the exponent of an
unramified twist per dimension is \(s_2L/g-fL/g=2L/g\).
By Lemma~\ref{lem:even-scalar-fourier-transport} the value of
\(g_\chi\) is raised to the residue degree. These degrees
sum to \(g\), giving total exponent \(4L\) in rank two.
Its phase is consequently \(G^4\), since \(L\) is odd and
\(G^8=1\); the old sign \(\nu_1\) has even exponent.
Thus the wild contribution at \(b=\infty\) is
\begin{equation}\label{eq:quadratic-even-calibration-3}
         \mathcal F=G^4[(\zeta_1\chi_{t_1})\zeta_2](b_2/P_0),
\end{equation}
where the two evaluations use norms from \(\mathcal A\) to their
respective fields.

To account for the origin stalks, tame terms and Fourier determinants,
use \(e_X,e_b\) for zero-extension local factors at infinity with
\(dX,db\), respectively. Put \(k_i=\det K_i\),
\(\kappa_i=\eps_0(D_i^{\rm tame},dT)\); Lemma~\ref{lem:even-rank-fourier-normalization} gives
\(k_i(T)=(-1)^{e_i}\kappa_i\) and
\(k_i|_{k^\times}=\alpha_i^{-1}\).
Let \(A_2=e_X(W_2\chi)\), \(D_j^*=\beta_j+C(t_j)\),
\(P_j=N_{E_j/F}D_j^*\) and \(x_\chi=T^{-1}/C(T)\).
For any \(V\) of slopes strictly below \(h\) and tame \(J\),
\[
 \frac{e_X(V\chi\otimes J)}{e_X(V\chi)^{\dim J}}
     =(\det J)(x_\chi)^{\dim V}.
\]
Indeed \(V\chi\) has pure slope \(h\). Replacing \(J-\dim J\)
by \(\det J-1\) in this ratio is valid by
\cite[Theorem~4.6]{DeligneHenniart}, since the difference has
rank zero, determinant one and no positive breaks.
At \(dT/T\) the tame variation of \(V\chi\) is that of
\(\chi\) to the power \(\dim V\), by the two-perturbation
argument in the proof of Lemma~\ref{lem:tame-tensor-drop}.
The Tate argument is \(C(T)^{-1}\), and changing to
\(dX=T^{-1}dT/T\) supplies \(T^{-1}\). In particular
\[
 k_i(x_\chi)=(-1)^{e_i L}\kappa_i^L\alpha_i(c_h).
\]
This keeps the unramified part of the entire tame determinant.

Let \(\mathcal X\) be the finite-unit sheaf of \(\chi\) on the
affine \(X\)-line. We give the common determinant calculation for
both Fourier pairings, still in \(\C^\times/\mathbf R_{>0}\).
Let \(\mathcal V\) be lisse of rank \(t\) on this line, with
all slopes \(h>1\) at infinity, and put
\(\mathcal J=\mathcal F^{-1}\mathcal V\).
Every finite linear twist has the same slopes. Hence its compact
cohomology lies in degree one, of dimension \(t(h-1)=tL\), by
duality and Grothendieck--Ogg--Shafarevich. The constant-conductor
criterion used in Lemma~\ref{lem:Fourier-cohomology-evaluation}
makes \(\mathcal J\) lisse on the entire finite line.
In particular \eqref{eq:loc-line} on the \(X\)-line gives
\[
 \det(\Fr\mid\mathcal J(0))=(-1)^{tL}e_X(\mathcal V).
\]
Pair \(\mathcal V\) with \(\widehat{\mathcal R}_2\).
Integrating the common kernel in either order gives the same
compact cohomology as for \(\mathcal J\otimes\mathcal R_2\),
up to a Tate twist. Both integrations use the shift \([1]\).
At \(b=0\) the actual tensor stalk is zero, while the generic
germ is \(D_2^{\rm tame}\) tensored by the unramified
\(\mathcal J(0)\). Each unramified eigenvalue thus enters
with exponent \(f\) by \eqref{eq:loc-rules}, including on
invariant summands. Applying \eqref{eq:loc-line} on both lines gives
\[
 e_X(\mathcal V\otimes\widehat{\mathcal R}_2)
 =e_b(\mathcal J\otimes R_2)\,
      \kappa_2^{tL}\bigl((-1)^{tL}e_X(\mathcal V)\bigr)^f .
\]

First take \(\mathcal V=\mathcal X\). Its transform has rank \(L\)
and determinant \((-1)^L\eps(\chi,dT/T)\) at zero since
\(\chi(T)=1\).
On the \(X\)-side the factors are \(A_2\) and
\(\eps(\chi)^f k_2(T^{-1}/C)\) by the elementary
tame-twist Tate formula. The discarded Fourier twist has positive phase.
Since \(T^{-1}/C\) has valuation \(L\), leading unit \(c_h^{-1}\),
we obtain the exact calibration
\begin{equation}\label{eq:quadratic-even-calibration-4}
 Z_2:=e_b\big({\rm Ind}_{M/B}(g_\chi\Lambda)\big)
                      =A_2\alpha_2(c_h).
\end{equation}
The raw sign on \(W_2\) has even exponent \(2(h-1)\).

Next take \(\mathcal V=\widehat{\mathcal R}_1\mathcal X\) and
write \(\mathcal H\) for \(\mathcal J\). This sheaf \(\mathcal V\)
is lisse of rank \(s_1\) on the finite line by
Lemma~\ref{lem:even-rank-fourier-normalization}. Both slopes
\(0,s_1/2\) before twisting are strictly below \(h\), as required.
Only the germ at infinity contributes to the wild transform.
For its product with \(R_2\), the tame part of \eqref{rev-odd-eq-20-2} relative to
\(Z_2^{e_1}\) is the single determinant
\(k_1(N_{M/K}(B/(\beta_2+C(z))))\).
In fact the logarithmic scalar characteristic element is \(H^{-1}\);
the \(db\) factor multiplies it by \(B\mathcal D(z)\).
Here the same rank-zero argument applies over each component of
\(M\) to the wild line \(g_\chi\Lambda\) and the restriction of
\(K_1(z)\). Induction introduces no constant in the quotient.
Since \(s_2 L>hf\), \(C(z)/\beta_2\) has positive valuation.
Thus \(B/(\beta_2+C(z))\) agrees with \(t_2\) up to a principal
unit. As \(u_2^f=\ell_2/B\), its norm to \(K\) is
\[
 N_{M/K}(t_2)\equiv a_2^f(\ell_2/B)^2
      =\mathfrak c_2 B^{-2}\pmod{U_K^1}.
\]
This uses the whole degree-\(f\) algebra, also when it splits.
Identifying \(z\) with \(T\) in the physical tame character gives
\(k_1(\mathfrak c_2)k_1(x_\chi)^2\). Equivalently the second
factor is \(k_1(T^{-2}/P_2)\), since
\(P_2/C(T)^2\) is principal.
The same \(g_\chi\)'s that occur in these tame factors are included
in \(Z_2^{e_1}\); thus
\begin{equation}\label{eq:quadratic-even-calibration-5}
       e_b(\mathcal H R_2)
       =\mathcal F Z_2^{e_1}k_1(\mathfrak c_2)k_1(T^{-2}/P_2).
\end{equation}

The determinant calculation above with \(t=s_1\) now gives the
\(b=0\) factor, since the sign on \(W_1\chi\) has exponent
\(2(h-1)\), which is even. This factor is
\[
 (-1)^{s_1Lf}[e_X(W_1\chi)e_X(K_1\chi)]^f\,\kappa_2^{s_1L}
\]
in addition to \eqref{eq:quadratic-even-calibration-5}. At \(X=\infty\), the three auxiliary factors
beside \(e_X(W_1W_2\chi)\) are
\[
 e_X(W_1\chi)^f k_2(x_\chi)^2,\quad
 A_2^{e_1}k_1(x_\chi)^2,\quad
 e_X(K_1\chi)^f k_2(x_\chi)^{e_1}.
\]
These are the three instances \(V=W_1,W_2,K_1\) of the tame
variation just proved. The raw signs on the wild blocks have
even exponents since they enter at ranks divisible by two.
The combined power \(k_2(x_\chi)^{s_1}\) cancels
\((-1)^{s_1Lf}\kappa_2^{s_1L}\) up to
\(\alpha_2(c_h)^{s_1}\). The quotient \(Z_2^{e_1}/A_2^{e_1}\)
contributes \(\alpha_2(c_h)^{e_1}\) by
\eqref{eq:quadratic-even-calibration-4}. Using
\eqref{eq:quadratic-even-calibration-5} and restoring
\(dT/T\) on the main \(X\)-side therefore gives
\begin{equation}\label{eq:quadratic-even-calibration-6}
 \eps(W_1W_2\chi,dT/T)
   =\mathcal F\,U_1^{2}U_2^{2}
                    \alpha_1(\mathfrak c_2)^{-1}\alpha_2(c_h)^{-2}.
\end{equation}

To apply reciprocity at the endpoints, first put \(D_1^*=\beta_1+C(t_1)\).
Then \(b_2=t_1D_1^*\), \(P_0=D_1^*(1+t_1/t_2)\).
The monic norm calculation of \eqref{rev-odd-eq-16-3} for the odd tame map \(b_2=\ell_2u_2^{-f}\)
gives
\[
 N_{\mathcal A/E_1}(b_2/P_0)
   =\mathfrak c_2\,t_1^{-2}/F_2(D_1^*)\cdot(1+O_{E_1}(t_1/b_2)).
\]
Here the last error is of depth at least \(2 h\).
The \(\zeta_1\chi_{t_1}\) kills it, since \(2h>s_1\), and
\(N_{E_1/F}(1+T^h O_{E_1})\subset U_F^{h+1}\) by the even
ramification-index trace.

For the second norm write \(t=t_1(v)=v^n A(v)\),
\(V=1/(b_1+B(t))=v^N A_V(v)\), \(n=2,\ N=nL\);
set \(z=t_2,\ y=1/b_2\). Prepare \(t+z=U_tP_t,\ V+y=U_VP_V\)
with monic Weierstrass polynomials. At \(t=z\) the identity
\(V+y=V y z(D_2^*+\beta_1)\) holds, where \(D_2^*=\beta_2+C(z)\).
Interchanging the two monic resultants gives
\[
 N_{V=y}(1+z/t)=z^{n+N}F_1(D_2^*) J(z,y),\quad
 J=\frac{N_{V=y}(U_t(v,z)/A(v))\,U_V(0,y)^n N_{t=z} A_V(v)}
         {U_t(0,z)^N N_{t=z}U_V(v,y)} .
\]
Both \(J(z,0)\) and \(J(0,y)\) equal
\(A_V(0)^n/A(0)^N=c_h^{-n}\), the last equality following from
\(V\sim t^L/c_h\). It follows that
\[
 N_{\mathcal A/E_2}(b_2/P_0)=
       c_h^{2}t_2^{-2}/F_1(D_2^*)\cdot (1+O_{E_2}(t_2/b_2)).
\]
This last error has depth at least \(s_2\); \(\zeta_2\) kills it by
its ordinary law and even residue trace. The monic identities
keep all inseparable multiplicities. Substituting the two norms
in \eqref{eq:quadratic-even-calibration-3} cancels every constant in \eqref{eq:quadratic-even-calibration-6}, giving
\begin{equation}\label{eq:quadratic-even-calibration-7}
  G^4(\zeta_1\chi_{t_1})(F_2(D_1^*))^{-1}\,
                 \zeta_2(F_1(D_2^*))^{-1}.
\end{equation}

Since \(\eps_F(\chi)=G\chi(C)^{-1}\), the scalar factor in
\eqref{eq:local-quadratic-high-predictor} is
\[
 G^4\chi(C)^{-4}
  \chi\bigl(N_{\mathcal B/F}(1+\gamma/C)\bigr)^{-1}
 =G^4\chi\bigl(N_{\mathcal B/F}(C+\gamma)\bigr)^{-1}.
\]
This is precisely the scalar part of
\eqref{eq:quadratic-even-calibration-7}; the two field-label
parts are the other two endpoint norms. Thus the arithmetic
and analytic factors agree, including the finite Gauss phase
\(G^4=(-1)^{[k:\mathbb F_2]}\). No distinctness of leading
residues was used in this even branch.

At \(h=\min(s_1,s_2)\), interchange the types so that
\(h=s_2=2b\), and put \(\alpha=s_1/2<h\). We first prove
the strict inequality needed for determinant stability. After an
unramified twist, take a finite Galois quotient for \(W_1\) and
let \(A\) be its last upper ramification group, at \(\alpha\).
All \(A\)-weights are nontrivial. Choose one weight and its
stabilizer; Clifford theory expresses \(W_1\) as induction from
that weight space. Modulo the kernel of the weight, the image
\(Z\) of \(A\) is central. Apply integral Brauer induction and
project onto this central character. A term
\(\Ind_J\lambda\) vanishes on projection unless
\(\lambda\) agrees with the chosen character on \(J\cap Z\);
otherwise the projected term is induced from the linear character
\(jz\mapsto\lambda(j)\alpha_Z(z)\) of \(JZ\).
Inflation and transitivity therefore express \(W_1\) as an
integral virtual sum of inductions from characters \(\lambda_L\)
on subgroups containing \(A\), each nontrivial on \(A\).

The permutation representation of each inducing extension \(L/F\)
has last positive break strictly below \(\alpha\), and
\(\lambda_L\) has break \(\psi_{L/F}(\alpha)\).
Every \(L/F\) is wildly ramified: a tame extension of odd
ramification index would give the nonintegral character Swan
conductor \(e_{L/F}\alpha\). Hence its convex Herbrand function,
vanishing at zero, has a strict increase of slope below
\(\alpha\). Equality at a midpoint would force it to be affine
on the whole interval, so
\[
  2\psi_{L/F}(h/2)<\psi_{L/F}(h).
\]
These statements use the subgroup index function and hold also
for non-Galois inducing fields. The character
\(\chi_L\lambda_L\) has break \(\psi_{L/F}(h)\), whereas
the restriction of
\(W_2-(1\oplus\det W_2)\) has largest break at most
\(\psi_{L/F}(b)<\psi_{L/F}(h)/2\).
Strict determinant stability \cite[Theorem~4.6]{DeligneHenniart},
followed by induction, gives
\[
 \eps(W_1W_2\chi)=
 \eps(W_1\chi)\eps(W_1\chi\omega_2),
 \qquad \omega_2=\det W_2.
\]
The induction constants cancel because the virtual test has rank
zero and trivial determinant.

For the integral calculation write
\[
 \begin{gathered}
 p=\Tr\beta_2,\qquad n=N\beta_2,\qquad
 c=C_\chi,\qquad C=c+\beta_2,\qquad D=c+\beta_1,\\
 U=F_1(C)/C^2,\qquad V=F_1(c)/c^2,\qquad
 g_C(Y)=N_{E_2/F}(Y+C).
 \end{gathered}
\]
We use \(v_F(T)=1\) on the algebraic closure, so that
\(v_F(p)\ge 1/2-b\) and \(v_F(n)=-2b\).
Lemma~\ref{lem:native-quadratic-high-scalar} gives
\[
 \frac{\eps(\tau_1\times(\tau_2\chi))}{\eps(\tau_2\chi)^2}
  =\zeta_1(g_C(\beta_1))^{-1}
       \zeta_2(U)^{-1}\chi(N_{E_2/F}U)^{-1}.
\]
The high scalar formula of
Lemma~\ref{lem:quadratic-high-scalar-gj} also gives
\[
 \frac{\eps(\tau_2\chi)}{\eps(\chi)^2}
 =\zeta_2(C)^{-1}\psi_F(p)\chi(NC/c^2)^{-1}
 =\omega_2(c)^{-1}\psi_F(n/c).
\]
Indeed \(1+\beta_2/c\) is ordinary for \(\zeta_2\);
its additive exponent \(p^2/c\) has positive valuation.
The scalar norm unit is ordinary for \(\chi\) and contributes
\(\psi_F(p+n/c)\). The remaining sign is retained in this
formula and becomes one on squaring.

Since \(\Sw\omega_2\le\lfloor b\rfloor<h/2\),
the characters \(\chi\) and \(\chi\omega_2\) have the same
ordinary coefficient and middle integral; their Tate quotient
is \(\omega_2(c)^{-1}\). Substituting the two standard scalar
formulas reduces the desired comparison to
\[
 \zeta_1\bigl(g_C(\beta_1)/D^2\bigr)
 \zeta_2(U/V)\chi\bigl(N_{E_2/F}U/V^2\bigr)=1,
 \qquad \zeta_2(V)=\omega_2(V).
\]
Each increment in \(U/V\) has valuation at least
\(2h-\alpha-b>b\), so \(\zeta_2(U/V)=1\).
The first argument is \(1+p/D+n/D^2\), which is ordinary
because \(h-b\ge h/2>\alpha/2\). Its additive exponent is
\(p\Tr_{E_1/F}(\beta_1/D)\): the norm term has
valuation at least \(2h-\alpha-2b>0\).

The scalar argument is the product, over the roots \(x\) of
\(F_1\) and the conjugates \(y\) of \(\beta_2\), of
\[
             1+\frac{xy}{(c+x)(c+y)}.
\]
Its increments have valuation greater than \(h/2\); products
of two increments disappear in the ordinary pairing with \(c\).
The scalar additive exponent is therefore
\[
 \Tr_{E_1/F}(\beta_1/D)
                         \sum_y\frac{cy}{c+y}.
\]
The sum differs from \(p\) by an element of valuation at least
\(h-2b=0\), and its trace multiplier has positive valuation.
Thus the two additive phases cancel in characteristic two.
All root products include inseparable multiplicities. The known
rank-two standard comparisons now give the same two factors as
the Weil calculation, including a Swan-one endpoint when present.

Now assume the distinctness condition and an odd
\(v<h<\min(s_1,s_2)\). Apply
Lemma~\ref{lem:quadratic-scalar-as-descent}. It either proves the
comparison after a scalar of Swan below \(v\) is absorbed into the
larger block, or expresses its ratio as a quotient of two ratios
at strictly smaller scalar Swan, over \(F\) and a ramified quadratic
extension. The explicit restricted types have the same Swans and
retain the distinctness condition. Induct simultaneously over all
finite extensions of the ground field on the integer scalar Swan.
The below-\(v\) cases use
Proposition~\ref{prop:local-quadratic-fourier-pair} and
Lemma~\ref{lem:quadratic-fourier-normalization}; the even cases
were proved above. Thus each lower ratio is one and so is the
original ratio.

The same computations with the contragredient type data prove the
dual identities. The logarithmic conductor is \(4h\), and the
determinants agree by the rank-two correspondence. Thus
Lemma~\ref{lem:local-factor-covariance} restores all spectral
parameters and all nontrivial additive characters.
\end{proof}

\begin{proposition}[Specialization of a dominant scalar pair]
\label{prop:local-quadratic-scalar-specialization}
Let the minimal ramified quadratic types have the same odd Swan
\(s>2\), and let the scalar \(\chi\) have Swan \(h>s/2\).
If the dominant-scalar comparison holds for distinct leading norm
residues over every finite extension of the constant field, it holds
for these types even when their leading residues coincide.
\end{proposition}
\begin{proof}
Write \(T=1/X\). Unramified twisting and its explicit conductor
exponent allow us to assume finite image for the two irreducible
Weil inputs and for \(\chi\): inertia has finite image, and some
power of Frobenius acts on either irreducible input by a scalar.
We use their Gabber--Katz extensions \(\mathcal V_1,\mathcal V_2,
\mathcal C\) to the \(X\)-torus, tame at zero and with the prescribed
arithmetic representations at infinity
\cite[Theorem~1.5.6]{KatzExtensions}. They are auxiliary sheaves
over the residue field \(k\). Choose an odd \(M\) divisible by
the order of tame inertia at zero on \(\mathcal V_1\). On the
parameter torus with coordinate \(v\) put \(\lambda=v^M\) and
use the family on the punctured projective \(X\)-line
\[
 \mathcal H_v=\mathcal V_1(\lambda X)\otimes\mathcal V_2(X)
                    \otimes\mathcal C(X).
\]
Here \(\mathcal V_1(\lambda X)\) denotes pullback by multiplication.
At zero the arithmetic tame germ is independent of \(v\)
over its field of definition. Indeed on the tame quotient with
inertia of order dividing \(M\), the parameter change lifts by
\(X^{1/M}\mapsto v X^{1/M}\); multiplication by \(v\) commutes
with the Frobenius of that field. At infinity each quadratic factor
has its original break \(s/2<h\), so the tensor has the single
break \(h\) for every geometric \(v\), and has rank four.

Extend by zero at both marked sections of
\(\mathbf P^1_X\times\mathbf G_{m,v}\). At each of these boundaries
the sum of rank and Swan conductor is constant. Deligne's
local-acyclicity criterion for relative curves
\cite[Theorem~2.1.1(ii) and Corollary~2.1.2]{LaumonSemi} gives universal local
acyclicity over the entire parameter torus. We apply the criterion to compatible integral lattices modulo powers of the coefficient prime: the wild inertia groups have order prime to that prime and keep the same Swan conductors. Proper base change thus
makes the determinant of compactly supported cohomology a lisse
line there. Equation \eqref{eq:loc-line} with \(dX/X\) identifies,
for each finite extension \(k'/k\), the ratio of its Frobenius values
at \(v\) and at \(1\), with the quotient of the two local arithmetic
epsilon factors at infinity, taking the determinant line or its dual
according to the product-formula convention. The zero germ
was fixed, hence its local factors cancel; all powers of \(|k'|\)
are fixed by the rank and conductor. At infinity the invariants
vanish. This gives a lisse line for the arithmetic \emph{ratio},
with its normalization at \(1\).

For the automorphic ratio in this family, keep the first type
field, its uniformizer, \(\beta_1\), and the unit character
\(\zeta_1\). Change its base map from \(T=t_1\) to \(T=\lambda t_1\).
Its Fourier datum changes \(b_1\) to \(\lambda b_1\) and retains
\(\zeta_1\AS(-\beta_1)\), so its individual rank-two
Fourier identification is precisely the pullback \(X\mapsto\lambda
X\). Its ordinary form \(\beta_1\,dt_1/t_1\) is preserved on each
fibre, and the permutation sign of the odd tame cover is unchanged:
multiplication by a root of unity acts by translation on the odd
cyclic root set, with sign one. The new leading norm residue is
\(c_1\lambda^s\). Over a constant extension of degree \(d\), the
field label is the norm pullback with its unramified
correction \((-1)^{d-1}\) from the single-block normalization.

Let \(C\) be the ordinary coefficient of \(\chi\) and
\(D=\beta_2+C\) on the fixed second field. By Lemma~\ref{lem:native-quadratic-high-scalar} the central phase is
\[
 \eps(\tau_2\chi)^2\,
 \zeta_1\!\left(f_D(\beta_1)\right)^{-1}
 \bigl[\zeta_2(\chi\circ N_{E_2/F})\bigr]
        \!\left(f_{1,\lambda}(D)/D^2\right)^{-1}.
\]
Here \(f_D(Y)=N_{E_2/F}(Y+D)\) is evaluated on the first field
with \(T=\lambda t_1\), and \(f_{1,\lambda}\) is the norm polynomial
of \(\beta_1\) for this new base map. Its coefficients are the
old coefficients with \(T\) replaced by \(T/\lambda\). The first
argument has fixed field valuation \(-4h\), and the second is a
unit with residue one, by strict scalar dominance. Thus the
unramified corrections to the norm-pulled field labels are trivial
on both arguments.

After dividing by fixed powers of their field
uniformizers, both arguments give morphisms from the entire
parameter torus to multiplicative unit quotients of arbitrarily
prescribed finite order. Indeed every coefficient needed to
compute such a jet is a Laurent polynomial in \(\lambda\);
inverting the second-field denominator is harmless since its leading
coefficient is a unit. A character of the finite group of \(k\)-points
of \((\OO/\pp^j)^\times\) is evaluated by its
rank-one Lang sheaf on that connected commutative group. At a
\(k'\)-point this evaluates the character of its norm to \(k\).
Consequently the two character ratios, relative to \(v=1\), are
Frobenius values of lisse lines on the parameter torus. The
standard factor \(\eps(\tau_2\chi)^2\) is independent of \(v\).

Fix the arithmetic and automorphic normalizations at \(v=1\). Their values over \(k'\) are
the \(d\)-th powers of the respective values over \(k\). For the
arithmetic value this follows by unramified induction: the
possible sign is \((-1)^{(d-1)4h}=1\) for the logarithmic
differential, and the induction constant to rank four is one.
For the automorphic value, norm pullback at each endpoint gives the
$d$-th power of its value over $k$, while the squared quadratic
standard factor has the same $d$-th power law by the rank-two standard
comparison and unramified induction. After tensoring the ratio of the two lisse lines with
the constant line given by the discrepancy at \(v=1\), we obtain
a lisse rank-one Weil sheaf whose Frobenius value at every closed
point is exactly the ratio of the local factors there. These
normalizing numbers are \(\ell\)-adic units for \(\ell\ne p\);
one may use the finite-image normalization of the preceding displayed formula together with the rank-one Tate epsilon factors. On the dense open \(c_1 v^{Ms}\ne c_2\), the
hypothesis over all finite constant fields makes every such
Frobenius value one. We give the elementary detection argument.
The geometric image is finite by the rank-one decomposition in
\S\ref{loc:punctures}. One closed point then makes the constant
eigenvalue torsion. A nontrivial image admits a nontrivial quotient
of prime order \(l\). A constant quotient is excluded by points
over all sufficiently large extensions. If \(l\ne p\), Kummer
theory after adjoining \(\mu_l\) gives \(c x^j\), with
\(l\nmid j\) for a geometrically nonconstant quotient. Over large
extensions a proportion \(1-1/l\) of the points have nontrivial
value. For \(l=p\) use a reduced Artin--Schreier polynomial
\(c+\sum_{j\in J}c_jx^j\) with nonzero exponents prime to \(p\).
Choose \(p^D>\max|j|\). On \(\mathbf F_{p^N}^{\times}\)
the trace polynomial has exponents \(jp^i\bmod(p^N-1)\),
\(0\le i<N\). For \(N>2D+2\) these residues are distinct:
a collision gives \(jp^h\equiv j'\) after interchanging the
indices if needed, \(0\le h\le N/2\). Size forces equality
in \(\mathbf Z\), hence \(h=0\) and \(j=j'\).
If \(J\ne\varnothing\) the resulting nonzero polynomial has at
most \(N|J|+1\) occupied residues. Multiplication by a monomial
moves a longest cyclic gap to the top, reducing the degree below
\(p^N-1\) by an unbounded amount. It cannot vanish off a fixed
finite set. Thus the line is trivial. Evaluation at \(v=1\)
proves the assertion.
\end{proof}

\begin{theorem}[Quadratic pairs irreducible on inertia]
\label{thm:local-ramified-quadratic-pairs}
Suppose both supercuspidal quadratic parameters are irreducible on
inertia. Then the rank-two Rankin--Selberg factors agree with the
Weil factors for every additive character, including the dual identities.
\end{theorem}
\begin{proof}
By the quadratic simple-type classification, each such representation
is a scalar twist of a scalar-minimal ramified type of positive odd
Swan conductor. Indeed the alternative minimal types are induced from
the unramified quadratic field and have an unramified quadratic
self-twist, which is unchanged by scalar twists.
Move all scalar twists to one side, and write \(s_i\) for the two
odd minimal Swans. An unramified or tame scalar, or one of smaller
break than \(v=\max(s_i)/2\), can be absorbed in the larger minimal
type. It retains its half-integral break and is still scalar-minimal:
a twist lowering it would also lower the original minimum.
Lemmas and Propositions~\ref{prop:local-quadratic-fourier-pair},
\ref{prop:local-quadratic-common-coefficient},
\ref{lem:local-two-swan-one-pair} and
\ref{prop:local-quadratic-aligned-coefficients} cover all such
minimal pairs. The Swan \(h\) of a wild scalar is integral,
so cannot equal \(v\).

If \(h>v\) and \(h>\min(s_i)\), attach it to
the larger minimal type. Its break now exceeds twice the
break of the other type, so Proposition~\ref{prop:quadratic-pair-separated-breaks}
applies. For \(v<h\le\min(s_i)\) use
Proposition~\ref{prop:local-quadratic-dominant-scalar}, followed
at coincident leading residues in the strict odd interior by
Proposition~\ref{prop:local-quadratic-scalar-specialization}.
The Swan-one endpoint is included in the boundary calculation.
In every case above the formulas use the complete field characters, not merely their conductors or leading residues. The Euler factors
and their duals also follow from Lemma~\ref{lem:equal-rank-cuspidal-euler}.
\end{proof}

\subsection{Mixed pairs and completion of the comparison}

\begin{proposition}[A quadratic unramified inducing field and a ramified quadratic type]
\label{prop:local-quadratic-mixed}
Suppose $K/F$ is unramified quadratic, $\alpha$ is a regular character of $K^\times$, and $\tau$ is a scalar translate of a scalar-minimal ramified quadratic type. Then the Rankin--Selberg factors of $\pi_\alpha\times\tau$ coincide with those of $(\Ind_{K/F}\alpha)\otimes\rec_2(\tau)$.
\end{proposition}
\begin{proof}
Transfer every scalar twist of the second representation to $\alpha$ by its norm. Write $2a-1$ for the resulting minimal Swan, $\beta\in E$ and $\lambda$ for its ordinary coefficient and field label, and $m=\Sw_K(\alpha)$. The possible breaks $a-1/2$ and $m$ are different, so the tensor has their larger break and no invariants. The unramified-twist criterion gives the same Euler factors for the representations and the duals.  For the epsilon factors, fix the logarithmic additive character and put
\[
     g(Y)=N_{E/F}(Y+\beta),\qquad f(Y)=N_{K/F}(Y+H),
\]
where $H$ is an ordinary coefficient for $\alpha$. On the arithmetic side tensor induction gives $\eps_K(\tau_K\otimes\alpha,\psi_K)$ since $\lambda_{K/F}(\psi_F)^2=1$. The local quadratic lift in Theorem~\ref{thm:quadratic-unramified-unit-lift} supplies $\beta$ and label $\unr_{EK}(-1)(\lambda\circ N_{EK/E})$ for $\tau_K$.

If $m<a$, remove every leading scalar digit of $\alpha$ by norm pullbacks and transfer the resulting scalar back to $\tau$. This keeps its Swan $2a-1$, since the scalar break is at most $m<a-1/2$. Thus the unramified type can have regular leading residue, or be tame. The tame case follows from Proposition~\ref{prop:quadratic-pair-separated-breaks}.
For positive $m$ Lemma~\ref{lem:quadratic-low-scalar-gj}, applied over \(K\), gives
\[
 \frac{\eps_K(\tau_K\otimes\alpha,\psi_K)}{\eps_F(\tau,\psi_F)^2}
  =-\alpha(g(H))^{-1}\lambda(f(\beta)/\beta^2)^{-1}.
\]
Indeed $1+H/\beta$ is principal, so its lifted rectifier is one, and unramified induction of $\tau_K$ introduces the minus sign from the odd conductor exponent of $\tau$.

We use the automorphic equal-rank row calculation of Lemma~\ref{lem:native-quadratic-resultant} over $F$, with high element $X=T^a\beta$ and low element $A=T^aH$. Write $p_X,n_X,p_A,n_A$ for the respective coefficients, $L=p_X+p_A$, $M=n_X+n_A$, $e=M+LX$ and $e'=M+LA$. We have $v_F(M)=1$, $L\in T\OO_F$; indeed $n_X$ has valuation one whereas $n_A\in T^2\OO_F$. The original row cut and its dual use only the support of the high ramified vector. They give exactly the domains $(N_2\cap\mathcal H)\backslash\mathcal H$ and its right translate by $e^{-1}$ in that proof, $\mathcal H=1+\frP^a$ for the period-two order of $X$.

For the low vector in the unramified type, use the type basis
$(1,T^m H)$, take the ordinary generic seed, and use the change of basis $\diag(1,T^{a-m})$
to $(1,A)$. Put $j=\lfloor a/2\rfloor,l=\lceil a/2\rceil$. A lower triangular factor in $\mathcal H$
has, after this change, diagonal level $l$ and lower level $j+a-m$, both at least $\lfloor
m/2\rfloor+1$. Thus it acts by the ordinary character, even for even $m$. In the upper--lower
factorization ${\varkappa}=u d$ the correction to $\tr(A({\varkappa}-I))$ is $u_{12}(d_{22}-1)$ of level
$j+1+l=a+1$. Hence the raw lower Whittaker value on $\mathcal H$ is the ordinary trace, as used in
the quoted calculation. The same applies after the shear $n(L)$, which preserves $\mathcal H$.

The second field element $e'/M=1+(L/M)A$ is principal in $K$, so it acts by the unramified type's
field character at all levels, including on the middle representation; its scalar part $M$ acts by the
central character. The shear, row Fourier volume, and determinant factors are now precisely those in
Lemma~\ref{lem:native-quadratic-resultant}. The unramified field label is
$\unr_K(-1)\alpha$ and $v_K(g(H))=-(2a-1)$. Thus the automorphic quotient by $\eps_F(\tau)^2$
is the displayed arithmetic quotient. Equivalently, the unnormalized two endpoint factors are the
labels at $g(H)$ and $f(\beta)$; the square of the standard odd type removes its value at $\beta^2$
with no additive sign.

Suppose $m\ge a$. Lemma~\ref{lem:quadratic-high-scalar-gj}, applied over $K$, gives
\[
 \frac{\eps_K(\tau_K\otimes\alpha,\psi_K)}{\eps_F(\pi_\alpha,\psi_F)^2}
 = \lambda(f(\beta))^{-1}\alpha(g(H)/H^2)^{-1}.
\]
The denominator agrees with $\eps_K(\alpha,\psi_K)^2$ by quadratic induction. The trace correction is one because $\Tr_{E/F}\beta$ has zero trace in $K/F$; the argument of the lifted rectifier has valuation $-2m$. The displayed quotient retains the entire even middle Tate factor in both numerator and denominator.

For the automorphic verification use the equal-rank calculation in Lemma~\ref{lem:native-quadratic-high-scalar}, comparing the low source $\tau$ to $1\boxplus1$, with common high test $\pi_\alpha$. We use the projected high vector of Lemma~\ref{lem:quadratic-companion-projector}; that lemma includes scalar leading coefficients, and we choose one that generates $K$. In the notation of the equal-rank calculation set $Z=T^mH$, $G=M_Z$, $A=T^m\beta$, $A_*=E_{21}$, with source companion polynomials having coefficients $p_i,n_i$. Put $L_i=p_i+p_Z$, $M_i=n_i+n_Z$, $P_i=M_i I+L_i A_i$, and $Q_i=M_i I+L_i G$, for $i=A,*$. Both $A_i$ have nilpotent Jordan reduction, $n_Z$ is a unit, and $Q_*=G^2$. Thus $P_i,Q_i$ are invertible and the two instances of each matrix are congruent modulo $T$, including for $\bar p_Z\ne0$. Their companion shear is unchanged. The row tests, original nonzero quotient volume, determinant cut, and dual domains ${\varkappa}P_i^{-1}$ for ${\varkappa}\in \mathsf K_l$, $l=\lceil m/2\rceil$, are those of the equal-rank calculation: the high vector has the same ordinary, upper and determinant laws as in Lemma~\ref{lem:quadratic-companion-projector}. Put $b=\lfloor m/2\rfloor+1$.

When the leading residue of the high input is scalar, write
\(\alpha=\alpha_0(\chi\circ N_{K/F})\) down to its first nonscalar
positive digit or its regular tame level \(m_0=0\). The scaled generator
is \(Z=T^m C_\chi+T^{m-m_0}Z_0\), with \(Z_0\) integral and primitive
also at level zero. The triangular basis change of
Lemma~\ref{lem:quadratic-companion-projector} starts with the ordinary vector
for \(\alpha_0\), or its principal-congruence-fixed finite Whittaker
vector at level zero. Thus the same projected test retains its action on \(1+T\OO_F[Z]\).

For both scalar and nonscalar reductions of \(P_i\) we apply Lemma~\ref{lem:quadratic-companion-projector}, equation~\eqref{eq:quadratic-companion-projector}, to the raw source vectors. Move the projector variable $t\in(N_2\cap \mathsf K_l)\mathsf K_b$ through $P_i^{-1}$ before extracting the field value of the raw vector at the right. For the source this value is $\lambda(g_Z(A))^{-1}$, where \(g_Z\) is the polynomial of \(Z\). For the reference it is one since $P_*$ is a scalar times a lower unipotent belonging after weighting by \(\diag(1,T^{m+1})\) to $\mathsf K_1$. The remaining argument of the raw source is ${\varkappa}P_i^{-1}tP_i\in \mathsf K_l$. Its linear trace in $t$ cancels the projector character because $P_i$ commutes with $A_i$. The remaining product trace and the upper--lower middle correction in \eqref{eq:quadratic-companion-projector} are identical for the two sources: the conjugated variables agree modulo $\mathsf K_{l+1}$, and the matrices $A_i$ agree modulo $T$. The error has level $2l+1>m$.

For the common high vector only the relative field action is needed. The ratio $Q_AQ_*^{-1}$ lies in $1+T\OO_F[Z]$ and centralizes $G$; it preserves the projector and acts by the principal field label, as proved in Lemma~\ref{lem:quadratic-companion-projector}, including its scalar-leading case. Leave the shared right translation by $Q_*^{-1}$ in both integrals. Its translated vector still has the ordinary $\mathsf K_b$-character since that subgroup is normal and $Q_*$ centralizes $G$. The two sheared arguments $n(L_i)^{-1}{\varkappa}n(L_i)$ agree modulo $\mathsf K_{l+1}$, so their reduced high-vector values after the ordinary traces are identical, even when the common value vanishes. The remaining linear, shear, and Fourier phases have difference
\[
 \psi_m\!\left(\bigl[(L_i,M_i+L_i p_i)-(L_*,M_*+L_*p_*)\bigr]
           ({\varkappa}+{\varkappa}^{-1}-2I)e_1\right)=1
\]
since the row difference is divisible by $T$ and the matrix increment has level $2l$. The translated quotient measures agree. Division by the reference therefore gives $\eps_F(\pi_\alpha)^2$ times the displayed two field values, after the common additive scaling removes $T^{2m}$. This proves the comparison with every middle phase retained. Scalar and additive covariance and the dual data complete the proof.
\end{proof}

\subsubsection{The comparison for all quadratic pairs}

\begin{corollary}[Local factors of quadratic pairs]
\label{cor:local-quadratic-pairs}
For two supercuspidal representations of $\GL_2(F)$ in characteristic
two, their Rankin--Selberg factors agree with the Weil factors of the
tensor product of their rank-two parameters.
\end{corollary}
\begin{proof}
If both parameters
are irreducible on inertia, use Theorem~\ref{thm:local-ramified-quadratic-pairs}.
If both are reducible on inertia, each is induced from a character
of the unramified quadratic field, so Proposition~\ref{prop:common-quadratic-pair}
applies. The remaining case is Proposition~\ref{prop:local-quadratic-mixed}.
This classification also holds after taking duals.
\end{proof}

\chapter{The unramified quartic stratum}\label{part:unramified-quartic}

Let the parameter be induced from a character of the unramified quartic
extension. We recover the character up to conjugacy and compare the
quadratic twists. Unramified quadratic tests can cancel its leading
term. We identify the residual rank-two factor before turning to
ramified tests and completing the comparison in
Theorem~\ref{rev-unr-exhaustion}.

Let $F_4/F$ be the unramified quartic extension, and let $\Gamma$
be a quasi-character of $F_4^\times$ with Galois orbit of length four.
We use the algebraically induced pair $(\pi,\Sigma)$ of
Proposition~\ref{prop:unramified-candidate-bijection}, with
$\Sigma=\Ind_{W_{F_4}}^{W_F}\Gamma$.
That proposition identifies the central character, and
Proposition~\ref{prop:unramified-quartic-character-comparison} proves
the character-twist identities. The following comparisons treat every
quadratic test; Theorem~\ref{rev-unr-exhaustion} completes this stratum.

\section{Matching unramified quadratic tests for a quartic inducing character}\runningguide{Part \thepart\quad\S\thesection\qquad Matching unramified quadratic tests for a quartic inducing character}
\label{sec:quartic-quadratic-tests}

Let the source be the supercuspidal representation attached to an unramified quartic quasi-character and the test a rank-two supercuspidal representation. After cancellation of the repeated quadratic leading residue, the quadratic representation $\Pi_\lambda$ over $K$ may still act nontrivially.

\subsection{The comparison integral and its midpoint sum}

\begin{definition}[Strict conductor gaps and field quasi-characters]
\label{def:quartic-strict-gap-data}
Let $F=k((T))$ have characteristic two, with $|k|=q$, and
let $L/K/F$ be the unramified tower of degrees two and two.
We use coefficient fields $k\subset k_2\subset k_4$ and the
fixed trace-compatible additive characters, with $\psi_F$
of conductor $T\OO_F$.
Choose integers
\[
 m\ge D>\delta\ge1,\qquad h=m-\delta,\qquad h_0=m-D.
\]
Let $\lambda:L^\times\to\C^\times$ and
$\xi,\zeta:K^\times\to\C^\times$ be continuous quasi-characters of Swan conductors $h_0,m,h$, respectively.
Assume that their ordinary coefficients are $c,t,v$, so that
\begin{align*}
 \lambda(1+y)&=\psi_L(T^{-h_0}cy)
   &&\left(y\in T^{\lfloor h_0/2\rfloor+1}\OO_L\right),\\
 \xi(1+y)&=\psi_K(T^{-m}ty)
   &&\left(y\in T^{\lfloor m/2\rfloor+1}\OO_K\right),\\
 \zeta(1+y)&=\psi_K(T^{-h}vy)
   &&\left(y\in T^{\lfloor h/2\rfloor+1}\OO_K\right).
\end{align*}
Here $c\in\OO_L$, $v\in\OO_K^\times$, and
$t\in\OO_K$ has residue generating $k_2/k$.
For $h_0=0$, the first condition just prescribes the ordinary
law on principal units.  Write $\sigma$ for the nonidentity
automorphism of $K/F$ and put
\[
 p_t=t+t^\sigma\in\OO_F^\times,\qquad
 \Gamma=\lambda(\xi\circ N_{L/K}),\qquad
 \eta=\xi^{-1}\zeta,\qquad
 \zeta_H=(\xi/\xi^\sigma)\zeta^\sigma.
\]
Define
\[
 \Sigma_{\Gamma,\eta}=
 \Ind_{W_L}^{W_F}\Gamma\otimes
 \Ind_{W_K}^{W_F}\eta,
 \qquad \upsilon=\lambda(T)\zeta(T)^2,
\]
and the field units
\[
 \begin{aligned}
 e_L&=v+T^{D-\delta}c,&
 e_H&=p_t+T^\delta v^\sigma+T^Dc,\\
 e&=e_Le_H,&
 b_*&=N_{L/K}(e_L)N_{L/K}(e_H)^\sigma.
 \end{aligned}
\]
Put $e_0=\bar e=\bar p_t\bar v$ and
$\iota_v=1_{\{\bar v\notin k\}}$.  The two Mackey characters are
\[
 \chi_L=\lambda(\zeta\circ N_{L/K}),\qquad
 \chi_H=\lambda(\zeta_H\circ N_{L/K}).
\]

Write the residue additive character as
\[
 \Psi_K(x)=(-1)^{\Tr_{k_2/\mathbb F_2}(\alpha_{\Psi} x)},
 \qquad \alpha_{\Psi}\in k^\times,
\]
which is possible by trace compatibility.
If $h$ is odd, put $\mathcal C_\zeta=1$.
If $h=2n$ is even, then for $x\in k_2$ and any lift
$\widetilde x\in\OO_K$, put
\[
 R_\zeta(x)=
 \frac{\zeta(1+T^n\widetilde x)}
      {\psi_K(T^{-n}v\widetilde x)},\qquad
 \tau_v=(\alpha_{\Psi}\bar v)^{-1/2},\qquad
 \mathcal C_\zeta=R_\zeta(\tau_v)^{-1}.
\]
\end{definition}

\begin{lemma}[Normal forms for the regular residual character]
The compact comparison may be put in the field normal
form of Definition~\ref{def:quartic-field-data} without
changing \(\Gamma\) or \(\eta\). At positive residual
Swan conductor the leading residue generates \(k_4/k_2\);
at residual depth zero the character is regular tame
and an auxiliary integral coefficient with generating
residue may be chosen. Successive removal of invariant
norm characters preserves regularity and terminates
in one of these two forms.
\end{lemma}

\begin{proof}
For the compact comparisons, retain the field data of
Definition~\ref{def:quartic-field-data}: when \(h_0>0\),
\(\bar c\) generates \(k_4/k_2\); when \(h_0=0\),
\(\lambda\) is regular tame and an auxiliary integral \(c\)
with generating residue may be chosen. These are normal forms for
regular \(\lambda\). Indeed, a leading coefficient in \(k_2\)
is removed by a character \(\theta\) of \(K^\times\) with that
ordinary coefficient, extended from its ordinary unit subgroup.
The replacements
\(\lambda\mapsto\lambda/(\theta\circ N_{L/K})\),
\(\xi\mapsto\xi\theta\), and \(\zeta\mapsto\zeta\theta\)
preserve both \(\Gamma\) and \(\eta\), and strictly decrease
the lower Swan conductor. Iteration ends at a generating leading
residue or a regular tame label. Regularity is preserved because
each removed norm character is invariant under \(\Gal(L/K)\).
Indeed on grade \(h_0>0\) the norm induces the residue trace,
so this removal kills the entire leading character, even in
characteristic two. Since \(h_0<h<m\), the heights \(h,m\)
and the leading residues of \(v,t\) are unchanged. Also
\(\theta(N_{L/K}T)=\theta(T)^2\), so \(\upsilon\) is unchanged.

In applications to canonical vectors all the cuts are taken
after this normalization, as in
Definition~\ref{def:quartic-simple-character-data}.
The number \(D\) can increase. In particular if initially
\(h_0>m/2\) and it falls to or below \(m/2\), then \(h>m/2\)
and the normalized data belong to the interpolation range.
If it stays above \(m/2\), choose the range by comparing the
new \(D\) with \(2\delta\). The Weil factor itself can be
evaluated in either presentation by
Proposition~\ref{prop:strict-gap-galois-phase} below, since
both Mackey characters are unchanged. This does not identify
individual summands of two compact averages.
\end{proof}

\subsubsection{The determinant shell and the Weil factor}

The determinant support can be fixed before any coefficient is
evaluated.  This avoids a range restriction coming from a single
congruence and keeps the central scalar visible.

\begin{lemma}[The determinant shell]
\label{lem:strict-gap-determinant-shell}
Let $1\le\delta<D$, $a=t+T^Dc$, $X=t+T^\delta v$, with
$v\in\OO_K^\times$, and retain the companion basis
$\mathcal E=(1,a,\rho,a\rho)$, $\rho=T^\delta e$.
Suppose $W$ is a finite average of right translates, integral
and invertible in the field-integral lattice, of a compactly induced
Whittaker function supported in $N_{\mathcal E}J$, where
$J\subset\bigcup_sT^s\GL_4(\OO_F)$.
For $j\in\GL_2(\OO_F)$, the value
\[
 W\!\left(\begin{pmatrix}0&I\\T^u j&0\end{pmatrix}\right)
\]
can be nonzero only if $u=-2\delta$.
\end{lemma}
\begin{proof}
In the field-integral basis $(1,t,c,tc)$ write
\[
 \begin{aligned}
 e&=\alpha_e+T^{D-\delta}d_e c,\\
 \alpha_e&=p_t v+T^\delta\Nm_{K/F}v+T^{2D-\delta}\Nm_{L/K}c,\\
 d_e&=p_t+T^\delta\Tr_{K/F}v+T^D\Tr_{L/K}c.
 \end{aligned}
\]
The companion transition factors as
\[
 C_{\mathcal E}=P_{\mathcal E}\Delta_{\mathcal E} Q_{\mathcal E},\qquad
 P_{\mathcal E}\in\GL_4(\OO_F),\quad
 \Delta_{\mathcal E}=\diag(I,T^DI),\quad Q_{\mathcal E}=n_+(U_0),
\]
where $U_0=T^\delta U_1$ and $U_1\in\GL_2(\OO_F)$.
Explicitly $P_{\mathcal E}=L_D\diag(I,D_0)$,
$L_D=\left(\begin{smallmatrix}I&0\\T^DE_{12}&I\end{smallmatrix}\right)$,
and
$U_0=T^\delta M_{\alpha_e}^{(t)}+T^{2D}M_{d_e\Nm(c)}^{(t)}E_{12}$;
the lower companion block gives $D_0\in\GL_2(\OO_F)$.
Since $Q_{\mathcal E}$ and $\Delta_{\mathcal E}$ normalize the full upper unipotent group,
$N_{\mathcal E}=P_{\mathcal E}N_4P_{\mathcal E}^{-1}$.

In the saturated basis $P_{\mathcal E}$, remove the left upper unipotent
factor $\Delta_{\mathcal E} Q_{\mathcal E}\Delta_{\mathcal E}^{-1}$.  The matrix in the statement becomes
\[
 \begin{pmatrix}
 0&T^{-D}I\\T^{u+D}j&-T^u jU_0
 \end{pmatrix}.
\]
Its last row generates the fractional ideal $T^{u+\delta}\OO_F$,
and its determinant has valuation $2u$.  Both invariants are
preserved by every right integral invertible translate.
A matrix in $N_4T^s\GL_4(\OO_F)$ has these
invariants $s$ and $4s$, respectively.  Nonzero support thus
forces $s=u+\delta$ and $4s=2u$, whence $u=-2\delta$.
\end{proof}

The canonical companion projections satisfy the integral-translate
hypothesis when $\ell\ge D+1$: their minimum upper-root valuation is $\ell-D\ge1$.

\begin{proposition}[Rankin--Selberg reduction]

\label{prop:strict-gap-rs-reduction}
Put $m=2\ell-1+\kappa$, $\kappa\in\{0,1\}$ and $b=\ell+\kappa$.
Let $1\le\delta<D$ and $\ell\ge D+1$.
Let $\pi_\Gamma$ and $\tau_\eta$ be supercuspidal representations
over $F$ of ranks four and two, with central characters $\omega_4$
and $\omega_2$.  We use Whittaker functions $W_\Gamma$ and $W_\eta$ with
$W_\Gamma(1)=W_\eta(1)=1$, opposite ordinary trace characters on
$\mathsf K_b$ and opposite right generic characters on $N\cap \mathsf K_\ell$.
Assume $W_\eta$ is the canonical quadratic Whittaker function, supported in
$N_2K^\times \mathsf K_\ell$, and $W_\Gamma$ satisfies the preceding
integral-translate hypothesis.  Set
\[
 \mathcal Z=\{z\in\OO_K^\times/U_K^b:
       T^{2\delta}(z^{-1}-b_*)\in T^\ell\OO_K\},\qquad
 \iota(z)=1_{\bar z\notin k}.
\]
With the exact unit-field coefficients $\mu_z,\mathcal B_z$,
\begin{equation}
\begin{split}
 \eps_F(s,\pi_\Gamma\times\tau_\eta,\psi_m)
 ={}&q^{4\delta(s-1/2)}q^{2\delta+\kappa}
       \omega_4(T)^{-\delta}\omega_2(T)^{-2\delta}\\
 &\times\sum_{z\in\mathcal Z}q^{\kappa\iota(z)}
       \psi_m(\mu_z)\mathcal B_zW_\eta(M_z).
\end{split}
\label{eq:strict-gap-full-rs-reduction}
\end{equation}
The condition defining $\mathcal Z$ is automatic if
$2\delta\ge\ell$.
\end{proposition}

\begin{proof}
We use the Rankin--Selberg functional equation of
\cite[pp.~387,391]{JPSS}, with self-dual additive measure for
$\psi_m$ and the same arbitrary quotient measure in both integrals.
Write $G=M_X$, $e_1=(1,0)^t$, $\mathbf r_2=(0,1)$ and
$\mathbf B=T^{2\delta}M_{b_*}e_1$.
The companion matrix has blocks $A_{12}=\mathbf B \mathbf r_2$,
$A_{21}=e_1\mathbf r_2$, with $G_{21}=1$.
In the original integral the right upper roots at depth $\ell$
force $\mathbf r_2g\equiv \mathbf r_2\pmod{T^b}$.
The quadratic support then gives $g\in N_2\mathsf K_b$.
The opposite ordinary characters cancel on this quotient, so
the original integral is
$C_0=\vol((N_2\cap \mathsf K_b)\backslash \mathsf K_b)$.

We use the dual chart \(P_0(g_\vee)n_+(\mathbf c\mathbf r_2)\)
from the proof of Theorem~\ref{thm:odd-nonmatching-quadratic},
with \(g_\vee=w_2g^{-t}\) and \(\mathbf c=-x^t\).
The column Jacobian is one and the determinant weight is
\(|\det g_\vee|^s\).
Right lower-left roots $Y=e_1y$ at
depth $b$ have trivial ordinary character and compare with
the left character $\psi_m(-y\mathbf c)$.  They force
$\mathbf c\in(T^\ell\OO_F)^2$.
Right genericity removes this column, whose self-dual volume is
$q^{m+1-2\ell}=q^\kappa$.
At column zero, arbitrary lower-left roots at depth $b$ give
\[
 g_\vee^{-1}e_1\equiv\mathbf B\pmod{T^\ell}.
\]
Quadratic support writes $g_\vee=nT^u j$, with
$j\in J_0=\OO_K^\times \mathsf K_\ell$.
The left characters cancel on $n$.
Lemma~\ref{lem:strict-gap-determinant-shell} fixes
$u=-2\delta$ even when the preceding congruence does not determine it;
the determinant weight is therefore $q^{4\delta s}$.

The remaining product is left $N_2\cap J_0$-invariant and
right $\mathsf K_b$-invariant.  Each quotient coset has volume $C_0$;
its representative normalizes $\mathsf K_b$.
For $\kappa=0$, the representatives are exactly $M_z$,
$z\in\mathcal Z$.  For $\kappa=1$, use
\[
 M_2(k)=\operatorname{Mul}(k_2)\oplus kE_{12}\oplus kE_{11}.
\]
Representatives are $(I+T^\ell vE_{11})M_z$, with $v\in k$.
The first-column condition imposes no further condition on $v$.
On each nonscalar residue class of $z$, the exact transverse
identity of Lemma~\ref{lem:transverse-identity} moves $v$ into
a permutation of the last unit digit.  The condition defining
$\mathcal Z$ and the residue of $z$ are preserved, so its sum
is $q$ times the field-unit sum on that residue class.
On a scalar residue class, the quadratic ordinary-space
operators for $E_{12}$ and $M_z^{-1}E_{11}M_z$ have commutator
$\Psi(cv)$.  The first operator fixes both the generic vector
and the normalized functional; hence $v\ne0$ contributes zero.
The further commutators have depth at least $3\ell>m$.
The transverse weight is thus $q^{\kappa\iota(z)}$,
including when several residue classes occur in $\mathcal Z$.

The quadratic central factor is $\omega_2(T)^{-2\delta}$.
We apply Lemma~\ref{lem:companion-factorization} with
$\rho=T^\delta e$. In its notation the upper unipotent has Whittaker
value $\psi_m(\mu_z)$ with $\mu_z=(UC_z^{-1})_{21}$. Write
\[
 \mathcal B_z=W_\Gamma\!\left(\diag(I_2,C_z)(M_e^{\mathcal E})^{-1}\right).
\]
Extracting the central scalar $T^{-\delta}$ from $\rho^{-1}$ gives
\[
 W_\Gamma(P_{2\delta}(M_z))
   =\omega_4(T)^{-\delta}\psi_m(\mu_z)\mathcal B_z.
\]
Insert these values, cancel $C_0$, and write
$q^{4\delta s}=q^{4\delta(s-1/2)}q^{2\delta}$.
The two supercuspidals have unequal ranks, so both Euler
factors are one and the gamma factor is the epsilon factor.
\end{proof}

\begin{proposition}[Weil epsilon factor for strict conductor gaps]
\label{prop:strict-gap-galois-phase}
For the strict-gap data of Definition~\ref{def:quartic-strict-gap-data},
the refinement $R_\zeta$ is lift-independent and
$R_\zeta(\tau_v)\in\{1,-1\}$ when $h$ is even.
For $\psi_m^{b_\psi}(x)=\psi_m(b_\psi x)$, $b_\psi\in F^\times$, one has
\begin{equation}
 \begin{split}
 \eps_F(s,\Sigma_{\Gamma,\eta},\psi_m^{b_\psi})
 ={}&(-1)^\delta\upsilon^{-\delta}
       q^{4\delta(s-1/2)}\mathcal C_\zeta
       \Gamma(e)^{-1}\eta(b_*)^{-1}\\
    &\quad\times\Gamma(b_\psi)^2\eta(b_\psi)^4
                       |b_\psi|_F^{8(s-1/2)}.
 \end{split}
 \label{eq:strict-gap-full-galois-factor}
\end{equation}
Both Euler factors of $\Sigma_{\Gamma,\eta}$ and its dual are one.
\end{proposition}

\begin{proof}
Mackey decomposition gives
\[
 \Sigma_{\Gamma,\eta}\simeq
 \Ind_{W_L}^{W_F}\chi_L
 \oplus\Ind_{W_L}^{W_F}\chi_H.
\]
Their Swan conductors are $h$ and $m$, with ordinary
coefficients $e_L$ and $e_H$.  In particular, the leading
coefficient of $\zeta_H$ is $p_t$, which is a unit.
The two unramified degree-four induction constants are
both $-1$ and cancel.  These constants include the
rank-one additive-conductor normalization; their induction
ratios contain no remaining power of $q^{s-1/2}$.

The inverse-character Tate convention is
\begin{align*}
 G_j(\chi)&=q_L^{-(j+1)/2}
   \sum_{u\in\OO_L^\times/U_L^{j+1}}
          \chi(u)^{-1}\psi_L(T^{-j}u),\\
 \eps_L(s,\chi,\psi_L)
      &=\chi(T)^j q_L^{-j(s-1/2)}G_j(\chi),
      \qquad q_L=q^4.
\end{align*}
Here $j$ is the Swan conductor.  The exponent of $\chi(T)$
is $j$ because the additive character has conductor
$T\OO_L$.  Write
\[
 P_H=\chi_H(e_H)^{-1}\psi_L(T^{-m}e_H),\qquad
 P_L=\chi_L(e_L)^{-1}\psi_L(T^{-h}e_L).
\]

For an odd Swan conductor the ordinary stationary sum has
no middle residue factor.  Thus $G_m(\chi_H)=P_H$ when
$m$ is odd, and $G_h(\chi_L)=P_L$ when $h$ is odd.
There are two even cases. Suppose first that $m=2M$.  Since $h\le2M-1$ and
$h_0\le2M-2$, both $\zeta$ and $\lambda$ are ordinary at
depth $M$.  The ordinary coefficient of $\zeta_H$ is
$p_t+T^\delta v^\sigma$.  Its middle function is
\[
 R_{\zeta_H}(x)=
 \frac{\zeta_H(1+T^M\widetilde x)}
 {\psi_K(T^{-M}(p_t+T^\delta v^\sigma)\widetilde x)}.
\]
Let $\tau_{p_t}=(\alpha_{\Psi}\bar p_t)^{-1/2}\in k$, and use its
coefficient-field lift in $F$.  The quotient
$\xi/\xi^\sigma$ is exactly one at $1+T^M\tau_{p_t}$.
The ordinary value of $\zeta^\sigma$ cancels the
$T^\delta v^\sigma$ term, because $M-h=\delta-M$.
The remaining additive argument belongs to $F$, on which
$\psi_K$ is trivial.  Hence
\[
 R_{\zeta_H}(\tau_{p_t})=1.
\]
The ordinary contribution of $\lambda$ cancels in the
middle function of $\chi_H$.  Norm expansion gives
\[
 R_{\chi_H}(x)=
 R_{\zeta_H}(\Tr_{k_4/k_2}x)
                  \Psi_K(\bar p_t N_{k_4/k_2}x).
\]
Proposition~\ref{prop:middle-norm-gauss}, with base field
$k_2$, evaluates the normalized inverse-refinement sum as
$-R_{\zeta_H}(\tau_{p_t})^{-1}=-1$.  Therefore
\[
 G_m(\chi_H)=-P_H\qquad(m\text{ even}).
\]
This conclusion uses the special character $\zeta_H$;
it is not a universal value for an arbitrary even-conductor
norm-pullback refinement.

Next suppose that $h=2n$.  The strict inequality $h_0<h$
gives
\[
 \lfloor h_0/2\rfloor+1\le n,
\]
so $\lambda$ is ordinary at the low middle depth.
Consequently its contribution again cancels exactly, and
\[
 R_{\chi_L}(x)=
 R_\zeta(\Tr_{k_4/k_2}x)
                    \Psi_K(\bar v N_{k_4/k_2}x).
\]
The same norm-pullback theorem gives
\[
 q^{-2}\sum_{x\in k_4}R_{\chi_L}(x)^{-1}
       =-R_\zeta(\tau_v)^{-1}.
\]
Thus
\[
 G_h(\chi_L)=-\mathcal C_\zeta P_L
                     \qquad(h\text{ even}).
\]
The ordinary law on $U_K^{n+1}$ proves lift independence,
and the complete refinement satisfies
\[
 R_\zeta(x)R_\zeta(y)=
 R_\zeta(x+y)\Psi_K(\bar vxy).
\]
In particular
\[
 R_\zeta(\tau_v)^2
   =(-1)^{\Tr_{k_2/\mathbb F_2}(1)}=1,
\]
because $[k_2:\mathbb F_2]$ is even.  Its sign is retained
in $\mathcal C_\zeta$.

The number of even conductors among $m,h$ has parity
$m-h=\delta$.  The preceding four parity cases therefore
combine to
\[
 G_m(\chi_H)G_h(\chi_L)
       =(-1)^\delta\mathcal C_\zeta P_HP_L.
\]
The two exterior additive values are both
$\psi_L(T^{-h_0}c)$: every other term in their arguments
lies in $K$, and $\psi_L|_K=1$.  Their product is one in
characteristic two.  Lemma~\ref{lem:cross-norm-characters} gives
\[
 \chi_H(e_H)\chi_L(e_L)=\Gamma(e)\eta(b_*)
\]
then gives
\[
 G_m(\chi_H)G_h(\chi_L)
  =(-1)^\delta\mathcal C_\zeta\Gamma(e)^{-1}\eta(b_*)^{-1}.
\]

All uniformizer values remain visible.  Since $\sigma(T)=T$
and $N_{L/K}(T)=T^2$, one has
\[
 \zeta_H(T)=\zeta(T),\qquad
 \chi_H(T)=\chi_L(T)=\upsilon.
\]
Before changing the additive character, the factor is
\begin{equation*}
 \begin{split}
 \eps_F(s,\Sigma_{\Gamma,\eta},\psi_F)
 ={}&(-1)^\delta\upsilon^{m+h}
       q^{-4(m+h)(s-1/2)}\mathcal C_\zeta\\
    &\qquad\times\Gamma(e)^{-1}\eta(b_*)^{-1}.
 \end{split}
\end{equation*}
Each degree-four induced determinant has uniformizer value
$-\chi(T)$, so $\det\Sigma_{\Gamma,\eta}(T)=\upsilon^2$.
Scaling by $T^{-m}$ contributes
\[
 \upsilon^{-2m}q^{8m(s-1/2)}.
\]
Using $m+h=2m-\delta$ leaves exactly
$\upsilon^{-\delta}q^{4\delta(s-1/2)}$.

For arbitrary $b_\psi\in F^\times$,
\[
 \det\Sigma_{\Gamma,\eta}(b_\psi)
   =\Gamma(b_\psi)^2\eta(b_\psi)^4;
\]
the unramified determinant signs vanish in the even powers.
The additive-covariance formula supplies the final factor
$\Gamma(b_\psi)^2\eta(b_\psi)^4|b_\psi|_F^{8(s-1/2)}$.
Both Mackey lines and their duals have positive Swan
conductor, hence no inertia invariants.  This also proves
the Euler-factor assertion.
\end{proof}

\begin{remark}

The strict inequalities are precisely what is needed to
remove the lower characters from the middle sums.  If the
top conductor is even, $h<m$ makes $\zeta$ ordinary at its
middle depth; if the low conductor is even, $h_0<h$ makes
$\lambda$ ordinary there.  No restriction on the parity of
$D$ or $\delta$ is otherwise required.  When $h$ is even,
the value $R_\zeta(\tau_v)$ cannot be omitted on the
basis of the leading coefficient alone.

Under the full-label central-character convention
$\omega_4(T)=-\Gamma(T)$ and $\omega_2(T)=-\eta(T)$,
\[
 \omega_4(T)^{-\delta}\omega_2(T)^{-2\delta}
        =(-1)^\delta\upsilon^{-\delta}.
\]
This is the central scalar produced by a reduction with field multiplier $\rho=T^\delta e$ and determinant shell $T^{-2\delta}$.
\end{remark}

\subsubsection{Character orthogonality at and above the midpoint}

Write $h=m-\delta$ and $h_0=m-D$.
The condition $D\ge2\delta$ is equivalently
$2h\ge m+h_0$: the test break is at or above the midpoint
of the two quartic breaks.
At equality with even top conductor, the first retained averaging
digit lies in the middle quotient of the quadratic type attached
to $\lambda$.  Its off-diagonal matrix coefficient replaces the
ordinary-character pairing used in the strict inequality case.

Retain the field quasi-characters and $\mathcal C_\zeta$ of
Definition~\ref{def:quartic-strict-gap-data}, and the vectors of
Theorem~\ref{thm:uniform-canonical-vectors}.
For the orthogonality calculation assume
\[
 \delta\ge1,\qquad D\ge2\delta,\qquad \ell\ge D+1,\qquad
 m=2\ell-1+\kappa,\quad \kappa\in\{0,1\},\quad b=\ell+\kappa.
\]
Put $r_\delta=b-\delta$.
The field elements $a,X,e,b_*$ and the coefficients
$\mu_z,\mathcal B_z$ are those of Proposition~\ref{prop:strict-gap-rs-reduction}.
The residue coefficient $\alpha_{\Psi}$ is fixed in
Definition~\ref{def:quartic-strict-gap-data}.

\begin{definition}[The adjoint of squaring]
For $f=\sum_i f_iT^i\in K$, define modulo $T\OO_K$
\[
 \mathcal C_\psi(f)=
 \alpha_{\Psi}^{-1}
       \sum_{i\le0}(\alpha_{\Psi} f_{2i})^{1/2}T^i .
\]
\end{definition}

\begin{lemma}[The critical unit class]
\label{lem:midpoint-critical-root}
Assume the data of Definition~\ref{def:quartic-strict-gap-data} satisfy
$D\ge2\delta$ and $\ell\ge D+1$.  The operator $\mathcal C_\psi$ satisfies
$\psi_K(fs^2)=\psi_K(\mathcal C_\psi(f)s)$ for
every $f\in K$ and $s\in\OO_K$.
If the quartic coefficient $\mathcal B_z$ is nonzero, then
\begin{equation}
 z^{-1}\equiv b_*+
 p_XT^{\ell-1}\mathcal C_\psi
       (T^{1+\kappa-\delta}vb_*)\pmod{T^\ell}.
 \label{eq:midpoint-critical-support}
\end{equation}
The right side defines a unique class $z_*\in\OO_K^\times/U_K^\ell$.
Writing $u_*=z_*^{-1}/b_*$, one has
$u_*\in U_K^{\lceil h/2\rceil}$.
If $h$ is even, its leading coefficient is
\[
 u_*\equiv1+T^{h/2}\tau_v\pmod{T^{h/2+1}},
 \qquad \tau_v=(\alpha_{\Psi}\bar v)^{-1/2}.
\]
If $h$ is odd, the allowed unit is in the ordinary range of
$\zeta$; its shift need not vanish.
\end{lemma}

\begin{proof}
Put $a_{\rm cmp}=b-2\delta$, and for $s=s_0+s_1X\in\OO_K$ set
\[
 L_s=\begin{pmatrix}0&0\\M_s&0\end{pmatrix},\qquad
 \mathsf C_s=M_\rho(s_0+s_1A),\qquad E_s=e(s_0+s_1a).
\]
The exact block identities of
Proposition~\ref{prop:block-multiplier} give
\[
 \mathsf C_s-L_s\in T^{2\delta}M_4(\OO_F),\qquad
 \tr(AL_s)=T^{2\delta}\operatorname{col}_X(b_*s),
\]
\[
 \tr(AL_s\mathsf C_s)
 \equiv T^{2\delta}\Tr_{K/F}(Xb_*s^2)
                    \pmod{T^{4\delta}\OO_F}.
\]
Indeed $u,H\in T^{2\delta}$ and $V-I\in T^D$;
every omitted product has depth at least $4\delta$.
Since $u,H\in T^{2\delta}$ and $V-I\in T^D$, the field identities give
\[
 \Tr_{L/K}E_s\in T^{D-\delta}\OO_K,\qquad
 N_{L/K}(E_s)\equiv b_*s^2\pmod{T^{2\delta}\OO_K}.
\]
For the norm congruence,
$N_{L/K}(e_H)\equiv N_{L/K}(e_H)^\sigma\pmod{T^{2\delta}}$ and
$N_{L/K}(s_0+s_1a)\equiv(s_0+s_1X)^2\pmod{T^{2\delta}}$.
These statements hold also at $D=2\delta$.

The field unit $l_s=1+T^{a_{\rm cmp}}\mathsf C_s=1+T^{r_\delta}E_s$ has the
eigenvalue $\Gamma(l_s)$.
The correction to $u_s=1+T^{a_{\rm cmp}}L_s$ is exactly
\[
 u_s^{-1}l_s=
 1+T^{a_{\rm cmp}}(\mathsf C_s+L_s)+T^{2a_{\rm cmp}}L_s\mathsf C_s\in \mathsf K_b^{(4)}.
\]
The ordinary threshold of $\lambda$ is
$b-\lfloor(D+\kappa)/2\rfloor\le r_\delta$.
The trace and norm of $T^{r_\delta}E_s$ have depths at least
$b+D-2\delta$ and $2r_\delta$, both at least $b$.
Thus the character formulas give
\[
 \Gamma(l_s)=
 \psi_F(T^{a_{\rm cmp}-m}\tr(A\mathsf C_s))\,
 \psi_K(T^{2r_\delta-m}tN_{L/K}(E_s)).
\]
In its ratio with the ordinary value of $u_s^{-1}l_s$,
the critical $t$-norm terms cancel.  The remaining term
uses $X-t=T^\delta v$, and the discarded norm and
matrix errors each have valuation at least $1+\kappa$.
Consequently
\begin{equation*}
 \pi_\Gamma(u_s)v_4=
 \psi_F(T^{1-\ell}\operatorname{col}_X(b_*s))\,
 \psi_K(T^{1+\kappa-\delta}vb_*s^2)v_4.
\end{equation*}
The exact matrix is
\[
 g_z=\begin{pmatrix}
 T^{-\delta}HM_{b_*}^{-1}&T^\delta I\\
 T^{-\delta}M_z&0
 \end{pmatrix},
 \qquad
 g_zu_sg_z^{-1}
 =1+T^b\begin{pmatrix}0&M_{s/z}\\0&0\end{pmatrix}.
\]
Its generic value is
$\psi_F(T^{1-\ell}\operatorname{col}_X(s/z))$.

For the squaring adjoint, compare the coefficients of $T^0$:
\[
 \Tr_{k_2/\mathbb F_2}
       (\alpha_{\Psi} f_{-2j}s_j^2)
 =
 \Tr_{k_2/\mathbb F_2}
       ((\alpha_{\Psi} f_{-2j})^{1/2}s_j).
\]
This proves the stated identity for $\mathcal C_\psi$.
Apply perfect trace duality to the lower-root character of
$\pi_\Gamma(u_s)v_4$ and the upper generic value to obtain
\eqref{eq:midpoint-critical-support}.
The first possible even exponent of
$T^{1+\kappa-\delta}vb_*$ gives
$v_K(u_*-1)\ge\lceil h/2\rceil$.
When $h$ is even, use
$\bar b_*=\bar p_t^{\,2}\bar v^{\,2}$ in its leading term;
the coefficient is $(\alpha_{\Psi}\bar v)^{-1/2}$.
\end{proof}

\begin{theorem}[Evaluation of the finite sum in the midpoint range]
\label{thm:finite-midpoint-evaluation}

Let $\pi_\Gamma$ over $F$ and $\tau_\eta$ over $F$ be the
canonical quartic and quadratic representations attached to the data of
Definition~\ref{def:quartic-strict-gap-data}, with
$D\ge2\delta$ and $\ell\ge D+1$.  For their canonical
Whittaker functions and the set $\mathcal Z$ of
Proposition~\ref{prop:strict-gap-rs-reduction}, one has
\begin{equation}
 q^{2\delta+\kappa(1+\iota_v)}
 \sum_{z\in\mathcal Z}
       \psi_m(\mu_z)\mathcal B_zW_\eta(M_z)
 =\mathcal C_\zeta\,\Gamma(e)^{-1}\eta(b_*)^{-1}.
 \label{eq:midpoint-full-finite-identity}
\end{equation}
\end{theorem}

\begin{proof}
Let $x$ range over the coefficient-field
representatives of $\OO_K/T^\delta$, and put
\[
 u_x=1+T^{r_\delta}x,\qquad z_x=(b_*u_x)^{-1},\qquad
 \mathcal F(x)=
 \psi_m(\mu_{z_x})\mathcal B_{z_x}\,
       \xi(u_x)\psi_K(T^{-h}v(u_x-1)).
\]
The normalized unit-sum identity is
\begin{equation}
 \sum_{x\bmod T^\delta}\mathcal F(x)
 =q^{-2\delta-\kappa}\Gamma(e)^{-1}
 \begin{cases}
  1,&\kappa=0,\\
  B_\xi(e_0^{-2}),&\kappa=1,
 \end{cases}
.
 \label{eq:midpoint-normalized-unit-sum}
\end{equation}
In the second case $B_\xi$ is the determinant-one
quadratic coefficient with the upper refinement.

Put
\[
 n_L=\left\lfloor\frac{D+\kappa}{2}\right\rfloor,\qquad
 N_{\rm av}=2D+2n_L,\qquad a_0=\ell-D.
\]
The average in
\eqref{eq:uniform-canonical-quotient} has weight $q^{-N_{\rm av}}$,
with $D$ semilinear digits and $n_L$ linear digits.
We use the integral splitting
$\End_{\OO_F}(\OO_K)
=\operatorname{Mul}(\OO_K)\oplus
 \operatorname{Mul}(\OO_K)\sigma$;
linear digit lifts are $K$-multipliers.
All matrices below are in the $L_D$-coordinates
\[
 L_D=\begin{pmatrix}I&0\\T^DN_{12}&I\end{pmatrix},\qquad
 N_{12}=E_{12},\qquad E=L_D^{-1}M_eL_D,\qquad
 \beta_0=L_D^{-1}M_\beta L_D.
\]
The character $\psi_N$ is transported to the $L_D$-coordinates, so
$\psi_N(n_+(R))$ denotes $\psi_N(n_R)$ for
$n_R=L_Dn_+(R)L_D^{-1}$.  The canonical averaging formula is
\[
 n_+(R)=\begin{pmatrix}I&R\\0&I\end{pmatrix},\qquad
 v_4=q^{-N_{\rm av}}\sum_{R\in\mathcal R}
             \psi_N(n_+(R))^{-1}\pi_\Gamma(n_+(R))v_{\mathrm{type}}.
\]
Retain $M_y^{(t)}$ for multiplication in $(1,t)$; bare $M_y$
denotes multiplication in the companion basis $(1,X)$.

\proofstep{1}{The unit normalization}\hypertarget{proofstep:1277954}{} 
Write $w_x=u_x^{-1}$ and write $u_{\mathrm{div}}$ for the
polynomial-division coefficient $u_0+u_1X$.
The exact $\mu$ and $V$ phases give
\[
 \psi_m(\mu_{z_x})\mathcal B_{z_x}
 =\psi_F(T^{r_\delta-m}\operatorname{col}_X(u_{\mathrm{div}}x))\,
                  \ell_4\pi_\Gamma(e^{-1}{\varkappa}(w_x))v_4,
\]
where ${\varkappa}(w)=e\diag(I,V^{-1}M_wV)e^{-1}$.
Its transported factorization is
\[
 D_x=E^{-1}{\varkappa}(w_x)E=N_xJ_x,\qquad
 J_x=\diag(I,H_x),
\]
\[
 H_x=D_0V^{-1}M_{w_x}VD_0^{-1},\qquad
 B_x=U_0(V^{-1}M_{w_x}V-I)T^{-D}D_0^{-1},
 \qquad N_x=n_+(B_xH_x^{-1}).
\]
Here $B_x$ has depth $b-D$ and $H_x-I$ has depth $r_\delta$,
with $K$-linear reduction modulo $T^b$.
Since $r_\delta\ge r_H=b-n_L$, one has $J_x\in H^1$.

Comparison with the $K$-linear block
$\diag(I,M_{w_x}^{(t)})$ retains its determinant value
$\xi(w_x)$.  The potentially shallow high-trace error is
\[
 \tr\bigl(
 M_t^{(t)}(B-I)B^{-1}(PBP^{-1}-B)\bigr),\qquad
 B=M_{w_x}^{(t)},\quad P\equiv p_t I\pmod{T^\delta}.
\]
The term linear in $P/p_t-I$ has zero trace, because
$M_t^{(t)}(B-I)B^{-1}$ commutes with $B$.
Its remainder has depth $2r_\delta+2\delta=2b>m$.
The low $c$-trace and the flag correction also have
positive remaining valuations.  Hence the character is
\[
 \theta(J_x)=
 \xi(w_x)\psi_K(-T^{-m}t(w_x-1))\,
           \psi_F(\tr(\beta_0(J_x-I))).
\]
The upper product $(N_x-I)(J_x-I)$ is exactly
\[
 T^{2r_\delta-D}U_0V^{-1}M_{x^2/u_x}VD_0^{-1}.
\]
Using $U_0/T^\delta\equiv M_{p_t v}^{(t)}\pmod{T^\delta}$ and
$(\beta_0)_{21}=T^{-h_0}p_t N_{12}+O(T^{-h_0+D})$,
its visible phase is
$\psi_K(T^{1+\kappa-\delta}vx^2)$.
The inverse-unit expansion in the normalization of
$\mathcal F(x)$ gives the identical phase.
Its cubic remainder has valuation
$\ell+2\kappa+1-2\delta>0$, and the
$u_{\mathrm{div}}$-remainder has valuation $1+\kappa$.
The exact trace identity
\[
 \tr(A({\varkappa}(w)-I))
 =\Tr_{K/F}(X(w-1))
       +\operatorname{col}_X(u_{\mathrm{div}}(w-1))
\]
therefore proves the complete baseline
\begin{equation}
 \xi(u_x)\psi_K(T^{-h}v(u_x-1))
 \psi_F(T^{r_\delta-m}\operatorname{col}_X(u_{\mathrm{div}}x))
          \psi_N(N_x)\theta(J_x)=1.
 \label{eq:midpoint-unit-baseline}
\end{equation}

\proofstep{2}{The semilinear digits}\hypertarget{proofstep:1280239}{} 
Write $R=\sum_{i=1}^D T^{a_0+i-1}R_i$.
First suppose $D\ge2\delta+\kappa$.
For $i=1,\ldots,\delta$, use the distinct ordinary partner
\[
 j_i=2\delta+1+\kappa-i,\qquad
 \Delta=T^{a_0+j_i-1}Z,\quad
 Z\in\operatorname{Mul}(k_2)\sigma .
\]
The exact Schur factorization gives
$E^{-1}n_+(\Delta)E=n_+(P_\Delta)h_\Delta$, with
$h_\Delta\in A_{b+\delta-i}\subset A_b$.
Its baseline product has diagonal depth
$2b+2\delta-2i>m$ and upper depth exceeding $h_0$.
Thus its inverse-generically weighted baseline is one.

Put $x_R=D_xE^{-1}n_+(R)E=I+\mathsf X$ and
$\mathsf Y=n_+(P_\Delta)-I$.
The blocks of $x_R-I$ have depths
\[
 (\ell-\delta,\ell-D;\ell+D-2\delta,\ell-\delta).
\]
The exact ordered commutator satisfies
\[
 c_{R,\Delta}-I=x_R^{-1}
    (\mathsf Y\mathsf X+\mathsf X\mathsf Y+
                         \mathsf Y\mathsf X\mathsf Y),
 \qquad \mathsf Y^2=0.
\]
Its upper depth is $h_0+\delta+1-i>h_0$;
the contribution from $R_i$ has diagonal depth $m$.
All inverse corrections have diagonal depth at least
$3\ell+\kappa-\delta-i>m$.

Inductively assume the earlier digits are $K$-linear.
The diagonal blocks of $E,E^{-1}$, and their off-diagonal
blocks after division by $T^{D-\delta}$, are $K$-linear
modulo $T^\delta$.  Products of their earlier linear
digits with the semilinear $Z$ therefore have identically
zero $F$-trace, including multiplication by $M_t^{(t)}$.
Their first non-$K$-linear error has depth at least $m+1$.
The retained translation character is exactly
\[
 \Psi\tr\left(
 M_{\bar t}^{(t)}
 [Z,M_{\bar p_t^2/e_0}^{(t)}R_i\bigl(M_{e_0}^{(t)}\bigr)^{-1}]
 \right).
\]
It is nondegenerate on
$M_2(k)/\operatorname{Mul}(k_2)$ for every $e_0$.
The identity
$x_{R+\Delta}=n_+(P_\Delta)x_Rc_{R,\Delta} h_\Delta$
uses left generic and right $H^1$ characters,
so the partner average removes the semilinear part
of $R_i$.  Induction removes all first $\delta$
semilinear digits.

\proofstep{3}{Support at the critical even boundary}\hypertarget{proofstep:1282178}{} 
Let $\kappa=1$ and $D=2\delta$.
Only the partner for $R_1$ is missing.
The middle depth of the quadratic type attached to $\lambda$ is
$r_{\mathrm{mid}}=\ell-\delta$.
Support in $N_{\mathcal E}J$ makes both factors integral:
the determinant fixes the field valuation, and the
first-column congruence absorbs the field unit into
$U_L^{r_{\mathrm{mid}}}\subset B_{r_{\mathrm{mid}}}$.
The two leading diagonal semilinear conditions force
$R_1$ to be $K$-linear when $e_0\notin k$.

For $e_0\in k^\times$, write $\gamma_{\mathrm{mid}}=\bar p_t/e_0$.
The support conditions give $R_1=M_s^{(t)}+a_{\rm nil}N_{12}$,
$s\in k_2$, $a_{\rm nil}\in k$.
Take the exact lower Schur factor of $x_R$ and remove
all within-block upper roots required by its full
support decomposition through depth $\ell-1$.
The remaining diagonal blocks are $K$-linear modulo
$T^\ell$.  Their class at depth $r_{\mathrm{mid}}$ in
$B_{r_{\mathrm{mid}}}/B_{r_{\mathrm{mid}}+1}$ is
$\diag(\gamma_{\mathrm{mid}}s,\gamma_{\mathrm{mid}}s)$.
The removed roots start at depth $r_{\mathrm{mid}}$, so the lower
depth-$\ell$ residue stays
$\gamma_{\mathrm{mid}}^2(M_s^{(t)}+a_{\rm nil}N_{12})$.

Absorb this central class using $U_K^{r_{\mathrm{mid}}}$,
and choose the remaining $H^1$-factor block diagonal.
The remaining factor lies in $A_\ell$ with lower
semilinear coordinate $\gamma_{\mathrm{mid}}^2a_{\rm nil}/\bar p_t$.
In the off-diagonal model the generic vector is
the characteristic function of zero; a nonzero lower
coordinate translates it away from zero.
The scalar residue torus action is the identity, so its
pointed coefficient vanishes unless $a_{\rm nil}=0$.
This is pointwise for every $x$ and every higher digit.
The scalar action of the absorbed central $K$-unit is retained.

The partner argument now starts at $i=2$;
its largest index is $j_2=2\delta=D$.
After the first $\delta$ semilinear digits are removed,
the class of the $K$-linear factor in
$B_{r_{\mathrm{mid}}}/B_{r_{\mathrm{mid}}+1}$ is central for both
residue cases, and
$j_R\in U_K^{r_{\mathrm{mid}}}B_{r_{\mathrm{mid}}+1}A_\ell\subset H^1A_\ell$.
This supplies the missing boundary step.

\proofstep{4}{The linear digits and the finite frame}\hypertarget{proofstep:1284346}{} 
Now
\[
 R\equiv T^{a_0}M_{s(T)}^{(t)}\pmod{T^{a_0+\delta}},
 \qquad s(T)\in\OO_K/T^\delta,
\]
and the Schur factor is in $J^1$.
Moreover $P_R\equiv R\pmod{T^{a_0+\delta}}$.
Since $H_x^{-1}-I=T^{r_\delta}M_x^{(t)}+O(T^b)$, the upper root from
commuting $J_x$ through $n_+(P_R)$ has entry
\[
 C=T^{h_0+1-\delta}M_{s(T)x}^{(t)}+O(T^{h_0+1}).
\]
The upper root formed from its first $\delta$, $K$-linear digits
belongs to $B_{r_H}$, since
\[
 h_0+1-\delta-r_H
       =\ell-D+(n_L-\delta)\ge1.
\]
The remainder is in $A_{h_0+1}\subset A_b$.
In the original integral basis, conjugation by $L_D$
changes the $K$-linear root only at depth
$m+1-\delta\ge b$, and its cross product has
high-trace valuation $h_0+2-2\delta>0$.
Its $H^1$-character is therefore
\[
 \theta(n_+(C))=\psi_K(T^{1-\delta}s(T)x).
\]
The $K$-linear determinant is one.  At depths smaller than $b$, only the restriction of $\theta$ to $B_{r_H}$ enters.
By \eqref{eq:midpoint-unit-baseline}, the remaining
coefficient is independent of $x$ apart from this character.
The ring sum gives
\[
 \sum_{x\bmod T^\delta}\psi_K(T^{1-\delta}s(T)x)
       =q^{2\delta}1_{\{s(T)=0\}}.
\]
Thus the first $\delta$ linear digits vanish before their scalar
action on the type of $\Pi_\lambda$ is evaluated.

Afterward $j_R\in A_\ell$.
The inverse-generic removal product has diagonal
depth $2\ell$ and upper depth $2\ell-D+\delta$.
For $\kappa=0$ both are invisible, and its exact
ordinary coefficient is one.
For $\kappa=1$ only the depth-$2\ell$ diagonal remains.
Put
\[
 R_{\delta+1}=M_s^{(t)}+M_{a_{\rm sl}}^{(t)}\sigma,\qquad
 z=\bar p_t e_0^{-1}s,\quad a'_{\rm sl}=\bar p_t e_0^{-1}a_{\rm sl},
\]
with $s=0$ when $n_L=\delta$.  The phase is
$\Psi_K(\bar t(z^2+a'_{\rm sl}(a'_{\rm sl})^\sigma))$.
The two central refinements multiply to
$R_\xi(z)^2=\Psi_K(\bar t z^2)$.
The remaining semilinear sum is exactly
\eqref{eq:quartic-tight-frame}, contributing
$qB_\xi(e_0^{-2})$.
Under the normalized tensor identification, $A_\ell$ acts
trivially on the factor carrying the type of $\Pi_\lambda$.
The normalized torus action of $e_0\in k_2^\times$ on that factor
is also the identity; the field scalar is
$\Gamma(e)^{-1}$.

There are $D-\delta-\kappa$ free semilinear digits,
$n_L-\delta$ free linear digits, the ring factor
$q^{2\delta}$, and the finite frame factor $q^\kappa$.
The exact count is
\[
 q^{-N_{\rm av}}q^{2(D-\delta-\kappa)}
        q^{2(n_L-\delta)}q^{2\delta}q^\kappa
       =q^{-2\delta-\kappa}.
\]
This proves \eqref{eq:midpoint-normalized-unit-sum},
including the critical equality, where $n_L=\delta$
and there is no free linear middle digit.

Finally Lemma~\ref{lem:midpoint-critical-root} places
every nonzero term of $\mathcal Z$ among the $z_x$.
On this support the ratio
\[
 \zeta(u_x)\psi_K(-T^{-h}v(u_x-1))
\]
is one for odd $h$ and equals $R_\zeta(\tau_v)$
for even $h$.
Higher ordinary digits cancel in the ratio; their
cross product with the middle digit has depth greater
than $h$.  The same ratio is constant on the remaining
$U_K^\ell/U_K^b$ fiber.

For odd top the quadratic field-unit coefficient is $\eta(z_x)$.
For even top its middle refinement is the inverse
of the $\xi$ refinement, since $\zeta$ is ordinary on
$U_K^\ell$; its field-unit coefficient is
$\eta(z_x)\overline{B_\xi(e_0^{-2})}$.
Exact quadratic duality gives
$|B_\xi(e_0^{-2})|^2=q^{-\iota_v}$.
Substitution in
\eqref{eq:midpoint-normalized-unit-sum} proves
\eqref{eq:midpoint-full-finite-identity}.
\end{proof}

\subsection{The rank-two functional equation below the midpoint}

The principal units in this range may act nontrivially on the lower
quadratic representation.  Keep that action while eliminating
the semilinear coordinates in the canonical model.

\begin{definition}[Parameters below the midpoint]
Suppose
\[
 \delta<D<2\delta,\qquad \ell\ge D+1.
\]
Retain $m=2\ell-1+\kappa$ and $b=\ell+\kappa$, and put
\[
 d_{\mathrm{rel}}=D-\delta,\qquad {j}_\delta=2\delta-D,\qquad s_\delta=\ell-\delta,
 \qquad a_0=\ell-D,\qquad
 n_L=\left\lfloor\frac{D+\kappa}{2}\right\rfloor.
\]
Thus $d_{\mathrm{rel}},{j}_\delta>0$, $r_J=a_0+n_L\ge s_\delta$, and the averaging quotient
\eqref{eq:uniform-canonical-quotient} has $n_L$ multiplication
coordinates and $D$ semilinear coordinates.  We use the integral
splitting
$M_2(\OO_F)=\operatorname{Mul}(\OO_K)
 \oplus\operatorname{Mul}(\OO_K)\sigma$ for its representatives.

\end{definition}

\begin{lemma}[Critical support below the midpoint]
\label{lem:short-gap-critical-support}
For the canonical quartic function over $F$, $\mathcal B_z\ne0$ implies
\begin{equation*}
 z^{-1}-b_*
 \equiv p_XT^{\ell-1-{j}_\delta}
 \mathcal C_\psi\!\left(T^{1+\kappa-\delta+2{j}_\delta}vb_*\right)
 \pmod {T^{\ell-{j}_\delta}}.
\end{equation*}
In particular, $z^{-1}/b_*\in U_K^{s_\delta+1}$.
\end{lemma}

\begin{proof}
For $x=x_0+x_1X\in\OO_K$, use the companion matrices
\[
 L_x=\begin{pmatrix}0&0\\M_x&0\end{pmatrix},
 \qquad \mathsf C_x=M_\rho(x_0+x_1A).
\]
Take the lower root at depth $b-D$.  The comparison field unit is
\[
 1+T^{b-D}\mathsf C_x
 =1+T^{\ell+\kappa-d_{\mathrm{rel}}}e(x_0+x_1a).
\]
It belongs to the principal-polynomial order.  The exact companion
blocks give $\mathsf C_x-L_x\in T^DM_4(\OO_F)$ and
\[
 (1+T^{b-D}L_x)^{-1}(1+T^{b-D}\mathsf C_x)\in \mathsf K_b^{(4)}.
\]
The field character and the ordinary character on the right are
therefore the eigencharacters of $v_4$.

Write $y_x=e(x_0+x_1a)$.  Directly,
\[
 \Tr_{L/K}(y_x)\in T^{d_{\mathrm{rel}}}\OO_K,\qquad
 \Nm_{L/K}(y_x)\equiv b_*x^2\pmod {T^D}.
\]
The comparison field depth is in the ordinary range of $\lambda$,
and its norm belongs to $U_K^b$, the ordinary range of $\xi$.
The second norm term and the companion product term have respective
leading traces
\[
 t\,b_*x^2,\qquad X\,b_*x^2.
\]
Their omitted terms both have remaining valuation
$1+\kappa+{j}_\delta>0$.  Dividing the two characters gives
\[
 \pi_\Gamma(1+T^{b-D}L_x)v_4
 =
 \psi_F\!\left(T^{1-\ell+{j}_\delta}
       \operatorname{col}_X(b_*x)\right)
 \psi_K\!\left(T^{1+\kappa-\delta+2{j}_\delta}vb_*x^2\right)v_4.
\]
Conjugation by $g_z$ replaces $b_*x$ in the
first factor by $z^{-1}x$.  Perfect trace duality and the
Cartier adjoint give the stated congruence for $z^{-1}-b_*$ modulo
$T^{\ell-{j}_\delta}$.

The first possible Cartier term has depth at least
$\lceil h/2\rceil$, and the unresolved fiber begins at depth
$\ell-{j}_\delta$.  Both depths are strictly greater than $s_\delta=\ell-\delta$.
This proves the last assertion, including $\ell=D+1$.
The lemma determines support only to the displayed precision;
the Mellin period for $\Pi_\lambda$ retains any remaining
$\zeta$ refinement.
\end{proof}

\begin{proposition}[Elimination of semilinear coordinates]
\label{prop:short-gap-semi-reduction}
In the canonical projection average, the first ${j}_\delta$ semilinear coordinates
vanish by support.  For even top the next semilinear coordinate
also vanishes pointwise.  The remaining semilinear coordinates
among $R_1,\ldots,R_\delta$ vanish by exact character sums.
After this operation the higher semilinear coordinates contribute
$q^{2(D-\delta-\kappa)}$ freely.  If $\kappa=1$, the sole additional
coordinate is the upper middle coordinate $R_{\delta+1}$.
The projection preserves every operator on the tensor factor
carrying the type of $\Pi_\lambda$.
\end{proposition}

\begin{proof}
Work in the exact $L_D$ chart.  Write
\[
 E=L_D^{-1}M_eL_D
   =\begin{pmatrix}A_e&B_e\\C_e&D_e\end{pmatrix},
 \qquad
 E^{-1}=\begin{pmatrix}A'_e&B'_e\\C'_e&D'_e\end{pmatrix}.
\]
Write
\[
 \begin{split}
 \alpha_e&=p_t v+T^\delta\Nm_{K/F}(v)
                     +T^{2D-\delta}\Nm_{L/K}(c),\\
 d_e&=p_t+T^\delta\Tr_{K/F}(v)+T^D\Tr_{L/K}(c).
 \end{split}
\]
Then $e=\alpha_e+T^{d_{\mathrm{rel}}} d_e c$, and the exact multiplication formula gives
\[
 C_e=T^{d_{\mathrm{rel}}}C_{e,0},\qquad C'_e=T^{d_{\mathrm{rel}}}C'_{e,0},
\]
where $C_{e,0},C'_{e,0},D_e$ are multiplication matrices modulo
$T^\delta$, and
$\bar C_{e,0}=M_{\bar p_t}^{(t)}$,
$\bar C'_{e,0}=M_{\bar p_t/e_0^2}^{(t)}$.
For example, the first possibly nonmultiplication term of $C_{e,0}$
is $T^\delta[N_{12},M_{\alpha_e}^{(t)}]$.
The formula for $e^{-1}$ has the same form.
The scalar-unit ratio $A_e^{-1}D_e$ is retained; it need not be
$1$ modulo $T^\delta$.

Put $R=T^{a_0}\mathsf R_{\rm norm}$ and
\[
 x=D_wE^{-1}n_+(R)E,\qquad
 D_w=\begin{pmatrix}I&B_w\\0&H_w\end{pmatrix},
 \quad w\in U_K^{s_\delta}.
\]
Suppose $x\in N_EJ$.  The determinant makes the field factor a
unit and the unipotent factor integral.  The first-column
congruence $x1\equiv1\bmod T^{s_\delta}$, together with $r_J\ge s_\delta$,
then puts the field factor in $U_L^{s_\delta}$.
The change of its multiplication matrix to the $L_D$ chart
has depth at least
\[
 s_\delta+D=\ell+d_{\mathrm{rel}}>\ell.
\]
The same valuation bound holds for the factor in $B_{r_J}$.
Thus the type factor
$j$ is multiplication-linear modulo $T^\ell$.
Because the flag group is exactly block upper triangular,
\[
 x_{22}^{-1}x_{21}=j_{22}^{-1}j_{21}.
\]
This identity cancels the whole lower diagonal unipotent factor.

Set $Y_{\rm low}=T^{-(\ell-{j}_\delta)}x_{22}^{-1}x_{21}$.  Exact multiplication gives
\[
 Y_{\rm low}=(I+T^{s_\delta}C'_{e,0}\mathsf R_{\rm norm} D_e)^{-1}C'_{e,0}\mathsf R_{\rm norm} C_{e,0},
 \qquad
 \mathsf R_{\rm norm}=(C'_{e,0})^{-1}Y_{\rm low}(C_{e,0}+T^{s_\delta}D_eY_{\rm low})^{-1}.
\]
The multiplication algebra is saturated, so $Y_{\rm low}$ is a multiplication
matrix modulo $T^{{j}_\delta}$.  Since ${j}_\delta<\delta$, the exact inverse formula
proves the same assertion for $\mathsf R_{\rm norm}$.
This proves the first support condition without truncating an
inverse series.

For even top, the next lower semilinear class, at depth $\ell$, is
\[
 M_{\bar p_t^2/e_0^2}^{(t)}(R_{{j}_\delta+1})_{\mathrm{sl}}.
\]
It is exactly the lower off-diagonal class in the normalized upper
Heisenberg quotient.  The action on the type of $\Pi_\lambda$
commutes with this upper algebra: its leading $t$-commutator trace is zero, its $c$-term has
valuation $D-\delta>0$, and its next high term has depth
at least $2\ell+s_\delta>m$.
The pointed pair has the same off-diagonal $\delta_0$ line
on both sides, and the normalized $e_0$ action fixes that line.
Consequently this coefficient is zero unless
$(R_{{j}_\delta+1})_{\mathrm{sl}}=0$.  The action on the tensor factor
carrying the type of $\Pi_\lambda$ has not been evaluated.

For the remaining coordinates, assume that the preceding
semilinear coordinates are zero and take
\[
 {j}_\delta+1+\kappa\le i\le\delta,\qquad
 j_i=2\delta+1+\kappa-i,\qquad
 \Delta=T^{t_i}Z,\quad t_i=\ell+{j}_\delta+\kappa-i .
\]
All partner coordinates $j_i$ are present and are distinct.
In the exact Schur factorization
\[
 E^{-1}n_+(\Delta)E=n_+(P_\Delta)h_\Delta
\]
one has $h_\Delta\in A_{b+\delta-i}$.
Its ordinary character and the left generic character satisfy
\[
 \psi_N(n_+(P_\Delta))\theta(h_\Delta)=\psi_N(n_+(\Delta)).
\]
The high and lower product errors have valuations at least
$2\delta+\kappa+1-2i$ and
$3\delta+\kappa+1-2i$, respectively, both positive.

Write $E^{-1}n_+(R)E=I+\mathsf X$ and $n_+(P_\Delta)=I+\mathsf Y$.
Then $\mathsf X^2=\mathsf Y^2=0$.  The ordered right commutator is
\[
 c_{R,\Delta}-I=\mathsf X\mathsf Y+\mathsf Y\mathsf X+\mathsf X\mathsf Y\mathsf X+\mathsf Y\mathsf X\mathsf Y+\mathsf X\mathsf Y\mathsf X\mathsf Y.
\]
It lies in the ordinary group.  Conjugating the left root
through $D_w$ adds only a character of valuation
$\delta+1-i\ge1$.

To control the cubic term, write
\[
 \beta_0=T^{-m}\mathsf M_t+\beta_{\mathrm{low}},\qquad
 \mathsf M_t=\diag(M_t^{(t)},M_t^{(t)}),\qquad
 \beta_{\mathrm{low}}\in T^{-h_0}M_4(\OO_F).
\]
The preceding zero conditions give $[\mathsf X,\mathsf M_t]$ an additional
$i-1$ digits.  Hence
\[
 \tr(\mathsf M_t\mathsf X\mathsf Y\mathsf X)
 =\tr([\mathsf X,\mathsf M_t]\mathsf X\mathsf Y)
\]
has remaining valuation at least $\ell-\delta>0$.
The term $\mathsf Y\mathsf X\mathsf Y$ has no diagonal part.  The quartic high trace has
valuation at least $2\ell+\kappa+1-2i>0$, and the lower trace of
$\mathsf X\mathsf Y+\mathsf Y\mathsf X$ has valuation at least $\delta+1-i>0$.
Only the following degree-$m$ character remains:
\begin{equation*}
 \Psi\!\left(
 \bar p_t^2\tr
 \bigl(M_{\bar t}^{(t)}
 [\bigl(M_{e_0}^{(t)}\bigr)^{-1}Z,\bigl(M_{e_0}^{(t)}\bigr)^{-1}R_i]\bigr)\right).
\end{equation*}
On the semilinear plane this is the standard nondegenerate
trace-commutator form multiplied by
$\bar p_t^2/\Nm_{k_2/k}(e_0)$.
The complete partner sum therefore annihilates $(R_i)_{\mathrm{sl}}$;
when that coordinate is zero the partner is exactly free.
Induction proves the statement.  None of these character sums
replaces an operator in the middle Heisenberg quotient of the
$\Pi_\lambda$ type by an ordinary character value.
\end{proof}

\subsubsection{Restriction to the lower quadratic representation}

\begin{definition}[The lower quadratic representation]
Fix the unramified tower $L/K/F$ and the labels
\[
 \Gamma=\lambda(\xi\circ N_{L/K}),\qquad
 \eta=\xi^{-1}\zeta
\]
of Definition~\ref{def:quartic-strict-gap-data}. Assume
$m=2\ell-1+\kappa$, $\kappa\in\{0,1\}$, and
$\delta<D<2\delta$.
Put
\[
 \begin{gathered}
 h=m-\delta,\qquad h_0=m-D,\qquad d_{\mathrm{rel}}=D-\delta,\qquad Q=q^2,\\
 a_\kappa=\ell-D+\kappa,\qquad
 r_\delta=a_\kappa+d_{\mathrm{rel}}=\ell-\delta+\kappa,\qquad
 n_L=\left\lfloor\frac{D+\kappa}{2}\right\rfloor,\\
 j_\lambda=\left\lceil\frac{h_0}{2}\right\rceil
   =\ell-D+n_L,\qquad
 \psi_c(x)=\psi_K(T^{-h_0}x).
 \end{gathered}
\]
Thus $a_\kappa<r_\delta\le j_\lambda$.  Let $\Pi_\lambda$ be the independently
constructed rank-two representation over $K$ with Weil label
$\Ind_{W_L}^{W_K}\lambda$.  Its central convention is
$\omega_{\Pi_\lambda}(T)=-\lambda(T)$.
Write
\[
 n(R)=\begin{pmatrix}1&R\\0&1\end{pmatrix},\qquad
 r_c=\Tr_{L/K}(c),\qquad n_c=N_{L/K}(c),
\]
and retain
\[
 e_L=v+T^{d_{\mathrm{rel}}}c,\qquad
 e_H=p_t+T^\delta v^\sigma+T^Dc,\qquad e=e_Le_H.
\]
Let $\iota_\lambda$ denote the pointed embedding of the quadratic
type into the quartic type.  The basic quadratic type vector
$v_{\lambda,0}$ and its generic functional $\ell_{\lambda,0}$ are normalized by
$\ell_{\lambda,0}(v_{\lambda,0})=1$.
All Haar measures used in a functional equation are the same
on its two sides.

\end{definition}

\begin{lemma}[Restriction to the quadratic model]
\label{lem:strict-core-local-bridge}
Assume the data of Definition~\ref{def:quartic-strict-gap-data} satisfy
$\ell\ge D+1$.
Let
\[
 \mathcal S_\kappa=n(T^{a_\kappa}\OO_K)\,B_{r_\delta},
 \qquad B_i=1+T^iM_2(\OO_K).
\]
On $\mathcal S_0$, the basic quartic Whittaker function, with an arbitrary
quadratic type vector $w$, is
\[
 W_{4,\iota_\lambda w}(g)=\xi(\det_Kg)\,W_{\lambda,w}(g).
\]
For $\kappa=1$, this identity holds after tensoring the
right-hand side with the fixed upper Heisenberg functional.
A right field factor $E_L=M_{e_L}$ and any right upper
operator remain in their tensor factors.  In particular
the assertion applies term by term to
\[
 \diag_K(1,u^{-1})E_L^{-1}n(R),
 \qquad u\in U_K^{r_\delta},\quad R\in T^{a_\kappa}\OO_K .
\]
The assertion includes the exact ordinary characters and
pointed normalization.  It concerns this finite neighborhood;
it does not assert global genericity of a restricted
quartic Whittaker functional.
\end{lemma}

\begin{proof}
We use the canonical type of
Theorem~\ref{thm:uniform-canonical-vectors}.
In the field-integral embedding $G_K=\GL_2(K)$,
\[
 J_4\cap G_K=J_\lambda,\qquad
 J_\lambda=L^\times B_{j_\lambda} .
\]
For odd top, the type on this group is
$(\xi\circ\det_K)\Lambda_\lambda$, including its uniformizer value.  For even top its principal part on
$J_\lambda\cap B_{r_\delta}$ is
$(\xi\circ\det_K)\Lambda_\lambda\otimes I_{\rm upper}$.
This is the normalized tensor identification of the types, including their central refinements.

For $g\in B_{r_\delta}$ and $Y\in T^\ell M_4(\OO_F)$, the high trace of the
term linear in $gYg^{-1}-Y$ is zero, since $g$ commutes with
multiplication by $t$.  Its next high term has depth at least
$2\ell+r_\delta>m$, and its low trace has remaining valuation
\[
 \ell+r_\delta-h_0=D+1-\delta>0.
\]
Thus this is commutation with each upper operator.  For a principal field unit, the commutator with $c$ is also zero; hence its
linear low trace vanishes and the preceding upper-operator identity applies.
The prescribed field character and the determinant-one
residue extension fix the tensor normalization.

For the support and character calculation put
\[
 N_{12}=E_{12},\qquad
 L_D=\begin{pmatrix}I&0\\T^DN_{12}&I\end{pmatrix}.
\]
Identifying $R\in K$ with its multiplication matrix, the
flag root has the exact ordered factorization
\[
 n_R=L_Dn_+(M_R^{(t)})L_D^{-1}=n_+(M_R^{(t)}){\varkappa}_R,
\]
\[
 {\varkappa}_R=
 \begin{pmatrix}
 I+T^DRN_{12}+T^{2D}RN_{12}RN_{12}&T^DRN_{12}R\\
 T^{2D}N_{12}RN_{12}&I+T^DN_{12}R
 \end{pmatrix}\in A_{\ell+\kappa}.
\]
For $R\in T^{a_\kappa}\OO_K$, both product traces
in this identity,
\[
 T^{2D-m}\tr(M_t^{(t)}RN_{12}RN_{12}),
 \qquad
 T^{D-h_0}\tr(RN_{12}R),
\]
have remaining valuation at least $1+\kappa$.  Hence
\begin{equation}
 \psi_N(n_R)\,\theta({\varkappa}_R)^{-1}=\psi_c(R).
 \label{eq:strict-core-ordered-flag}
\end{equation}

Suppose $g\in\mathcal S_\kappa$ lies in $N_{\mathcal E}J_4$,
and write $g=n\,l\,b_\lambda\,a_\ell$ with
$l\in L^\times$, $b_\lambda\in B_{j_\lambda}$, and $a_\ell\in A_\ell$.
Its determinant makes $l$ a unit; consequently $n$ is
integral.  The flag fixes $1$.  Since
$g1\equiv1\pmod{T^{r_\delta}}$ and $j_\lambda\ge r_\delta$,
its first column forces $l\in U_L^{r_\delta}$.
In the $L_D$ chart, both $g$ and its type factor are
$K$-linear modulo $T^\ell$.  Each within-block unipotent
direction is therefore the identity modulo $T^\ell$:
a first nonzero residue would be a nonzero nilpotent in
the multiplication field $k_2$, which is impossible.
The remaining upper block is a multiplier $R$ of depth
at least $a_\kappa$.  Thus
\[
 n=n_Rn_0,\quad n_0\in N_{\mathcal E}\cap A_\ell,\qquad
 j_K=n(R)^{-1}g={\varkappa}_Rn_0lb_\lambda a_\ell\in J_\lambda .
\]
Conversely, each such factorization in $\GL_2(K)$ gives the
required factorization in $N_{\mathcal E}J_4$. We have
$n_{R_1}J_4=n_{R_2}J_4$ if and only if $R_2-R_1\in T^{j_\lambda}\OO_K$. The first-column
condition for a supported element of $\mathcal S_\kappa$ forces
this congruence, so it gives the full support relation.

For even top, $n_0$ need not belong to $A_{\ell+1}$.
Its cancellation uses the left generic functional:
$\ell_\Lambda\Lambda_\Gamma(n_0)=\psi_N(n_0)\ell_\Lambda$.
It does not use scalarity of $\Lambda_\Gamma(n_0)$.
The factor ${\varkappa}_R$ is ordinary in both parities.
Combining this cancellation with
\eqref{eq:strict-core-ordered-flag} gives the quadratic Whittaker function
with its determinant twist.  On
$n(T^{j_\lambda}\OO_K)=N_K\cap J_\lambda$, the same ordered
identity identifies the $\psi_c$-generic character on the type of
$\Pi_\lambda$.  The one-dimensional generic line and its value-one
normalization identify the functional on every vector in that
type space.

Finally $E_L$ normalizes $\mathcal S_\kappa$:
conjugation of an upper root of depth $a_\kappa$ by
$E_L^{\pm1}$ has upper, diagonal, and lower depths at least
$a_\kappa,r_\delta,r_\delta+d_{\mathrm{rel}}$, respectively.
Also $E_L\in J_\lambda$.  This proves the last assertion.
For even top its residue belongs to $k_2^\times$, and its
normalized torus operator acts on the upper tensor factor.
\end{proof}

\begin{lemma}[The quadratic projector and its Kirillov function]
\label{lem:strict-core-kirillov}
Assume the data of Definition~\ref{def:quartic-strict-gap-data} satisfy
$\ell\ge D+1$.
The reduced quadratic projection is
\begin{equation}
 \mathsf P_{\lambda,\kappa}=
 Q^{-(n_L-\kappa)}
 \sum_{R\in T^{a_\kappa}\OO_K/T^{j_\lambda}\OO_K}
   \psi_c(-R)\,\Pi_\lambda(n(R)),\qquad
 v_N=\mathsf P_{\lambda,\kappa} v_{\lambda,0}.
 \label{eq:quadratic-projector-average}
\end{equation}
Its Kirillov function for $\psi_c$ is
\begin{equation}
 W_{\lambda,v_N}(\diag(y,1))
       =\mathbf1_{U_K^\ell}(y).
 \label{eq:strict-core-kirillov-row}
\end{equation}
The averaging measure in \eqref{eq:quadratic-projector-average}
is a probability measure.
\end{lemma}

\begin{proof}
The averaging quotient and its ordered character
are those of \eqref{eq:uniform-canonical-quotient} and
\eqref{eq:strict-core-ordered-flag}.
Its remaining linear quotient has
$Q^{j_\lambda-a_\kappa}=Q^{n_L-\kappa}$ elements, giving exactly
\eqref{eq:quadratic-projector-average}.
Right genericity on $n(T^{a_\kappa}\OO_K)$ forces
\[
 y-1\in T^{h_0+1-a_\kappa}\OO_K=T^\ell\OO_K .
\]
On this subgroup the original ordinary type value on
$\diag(y,1)$ is one: in the basis $(1,c)$,
the upper-left entry of $M_c$ is zero.
The probability average preserves this value, proving
\eqref{eq:strict-core-kirillov-row}.

\end{proof}

\begin{lemma}[Extraction of the high-conductor field unit]
\label{lem:strict-core-high-unit}
Assume the data of Definition~\ref{def:quartic-strict-gap-data} satisfy
$\ell\ge D+1$.
The vector $E_cv_{\mathrm{type}}$ is an eigenvector for
multiplication by $e_H$, with eigenvalue $\Gamma(e_H)$.
Consequently extracting this factor and setting
$z'=zN_{L/K}(e_H)^\sigma$ contributes exactly
\begin{equation*}
 \Gamma(e_H)^{-1}\eta(N_{L/K}(e_H)^\sigma)^{-1}
     =\chi_H(e_H)^{-1}.
\end{equation*}
For even $m$, apply this identity after the first averaging-digit
reduction, with $e_H$ acting directly on
$q^{-4}E_cv_{\mathrm{type}}$.
\end{lemma}

\begin{proof}
The companion order is
\[
 \OO_F[a]=\OO_K+T^D\OO_Kc.
\]
Indeed Newton iteration for the separable polynomial of
$t$, starting at $a=t+T^Dc$, recovers $t$ inside this
closed order.  It follows that $e_H$ is an order unit.
Moreover $e_H/p_t\in U_L^1$, so the initial type vector
has its eigenvalue $\Gamma(e_H)$.
This order unit preserves the companion lattice and
commutes with $A=M_a$, hence normalizes the ordinary
projector and its trace character.  It therefore
commutes with that projector. The same eigenvalue holds for every
scalar multiple of \(E_cv_{\mathrm{type}}\).
The equality with $\chi_H(e_H)^{-1}$ follows
by substituting the definitions of $\Gamma$ and
$\eta$; no unit or uniformizer scalar is suppressed.
\end{proof}

\begin{proposition}[Evaluation of the quadratic Mellin period]
\label{prop:strict-core-mellin}
Assume the data of Definition~\ref{def:quartic-strict-gap-data} satisfy
$\ell\ge D+1$.
Put
\[
 N_L=N_{L/K}(e_L),\qquad \beta_v=v/T^{d_{\mathrm{rel}}},\qquad E_L=M_{e_L}.
\]
For the projected vector
$v_N=\mathsf P_{\lambda,\kappa}v_{\lambda,0}$ of
\eqref{eq:quadratic-projector-average}, define
\begin{equation}
 \begin{split}
 \mathcal M_\ell={}&\zeta(N_L)^{-1}
 \sum_{u\in\OO_K^\times/U_K^\ell}
   \zeta(u)^{-1}\psi_c((\beta_v+r_c)(u-1))\\
 &\hspace{13mm}\cdot
 W_{\lambda,v_N}\bigl(\diag(1,u^{-1})E_L^{-1}\bigr).
 \end{split}
 \label{eq:strict-core-period}
\end{equation}
The unit sum is an unnormalized counting sum.
The summand vanishes unless $u\in U_K^{r_\delta}$.  Moreover,
\begin{equation}
 \mathcal M_\ell=\chi_L(e_L)^{-1}\mathcal C_\zeta,
 \label{eq:strict-core-period-value}
\end{equation}
where $\mathcal C_\zeta=1$ for odd $h$, and for
$h=2n$ it is the complete selected refinement
$R_\zeta(\tau_v)^{-1}$ of
Proposition~\ref{prop:strict-gap-galois-phase}.
\end{proposition}

\begin{proof}
We evaluate the stated rank-two period directly. Its support
restriction will follow from the type support in the dual integral.
The comparison with the quartic unit action is made in
Proposition~\ref{prop:quadratic-projector-comparison} below.

The rank-two functional equation over $K$ evaluates this finite period.
In the basis $(1,c)$,
\[
 E_L=\begin{pmatrix}v&T^{d_{\mathrm{rel}}}n_c\\T^{d_{\mathrm{rel}}}&v+T^{d_{\mathrm{rel}}}r_c\end{pmatrix}.
\]
Direct multiplication gives the exact Bruhat identity
\begin{equation}
 \diag(1,u^{-1})E_L^{-1}
 =n\bigl(u(\beta_v+r_c)\bigr)\,
 T^{-d_{\mathrm{rel}}}w_2\diag\left(\frac{T^{2d_{\mathrm{rel}}}}{uN_L},1\right)
 n(\beta_v).
 \label{eq:strict-core-bruhat}
\end{equation}
Let $v'=\Pi_\lambda(n(\beta_v))v_N$.
By \eqref{eq:strict-core-kirillov-row}, its original
Mellin integral is
\begin{equation}
 \begin{split}
 Z(s)&=\int_{K^\times}
 W_{\lambda,v'}(\diag(y,1))
       \zeta(y)|y|_K^{s-1/2}\,\mathrm{d}^\times y\\
 &=\psi_c(\beta_v)\vol(U_K^\ell).
 \end{split}
 \label{eq:strict-core-original-mellin}
\end{equation}
Indeed $\zeta$ is ordinary on $U_K^\ell$, where
$\zeta(y)=\psi_c(\beta_v(y-1))$; this cancels the
variable part of $\psi_c(y\beta_v)$.

The dual integral is supported pointwise on
$v_K(y)=2d_{\mathrm{rel}}$.  For every parameter $R$ in the
average defining $v_N$, the matrix
\[
 w_2\diag(y,1)n(\beta_v+R)
\]
has determinant valuation $v_K(y)$ and bottom-row ideal
valuation $v_K(y)-d_{\mathrm{rel}}$.  On $N_KT^\nu\GL_2(\OO_K)$
these valuations are $2\nu$ and $\nu$, forcing the assertion.
On this shell put $y=T^{2d_{\mathrm{rel}}}/(uN_L)$.
The support also forces $u\in U_K^{r_\delta}$.
To see this, in the summand indexed by $R$ move $E_L$ to the
right type factor.  The remaining matrix has upper depth
$a_\kappa$, diagonal congruent to $(1,u^{-1})$ modulo
$T^{r_\delta}$, and lower depth $r_\delta+d_{\mathrm{rel}}$.
In this factorization into $N_KL^\times B_{j_\lambda}$ inside
$\GL_2(K)$, all factors are integral.  The lower and upper-left entries force
its field factor to be scalar one modulo $T^{r_\delta}$;
the lower-right entry then gives $u\equiv1$.
The weighted dual integrand is invariant under
$U_K^\ell$.  The vector $v_N$ is fixed by
$\diag(u_1,1)$ for $u_1\in U_K^\ell$, and
\[
 \Pi_\lambda(\diag(u_1,1))v'
       =\psi_c(\beta_v(u_1-1))v'.
\]
Multiplication by $\zeta(u_1)$ cancels this eigenvalue.
Consequently every dual coset has measure
$\vol(U_K^\ell)$, exactly the factor in
\eqref{eq:strict-core-original-mellin}.
There is no additional $Q-1$ or last-digit factor.

With the inverse-character convention for the functional
equation, its dual integral is
\[
 Z^\vee(s)=\int_{K^\times}
 W_{\lambda,v'}(w_2\diag(y,1))
       \zeta(y)|y|_K^{s-1/2}\,\mathrm{d}^\times y .
\]
After the substitution $y=u_1^{-1}$ in
$\widetilde W(\diag(u_1,1))
=W(w_2\diag(u_1^{-1},1))$.
It satisfies
$Z^\vee(s)=\eps_K(s,\Pi_\lambda\times\zeta,\psi_c)Z(s)$.
Both Euler factors are one, since $\Pi_\lambda$ is
supercuspidal.  Equation~\eqref{eq:strict-core-bruhat}
therefore gives
\[
 \mathcal M_\ell=
 \omega_{\Pi_\lambda}(T)^{-d_{\mathrm{rel}}}\zeta(T)^{-2d_{\mathrm{rel}}}
 \psi_c(r_c)\,Q^{2d_{\mathrm{rel}}(s-1/2)}
 \eps_K(s,\Pi_\lambda\times\zeta,\psi_c).
\]
Here the two fixed $\beta_v$ phases cancel in
characteristic two.

The rank-two comparison and the
rank-one norm-pullback calculation give
\[
 \begin{split}
 \eps_K(s,\Pi_\lambda\times\zeta,\psi_c)
 ={}&(-1)^{h_0+1}
   \{\lambda(T)\zeta(T)^2\}^{d_{\mathrm{rel}}}
   Q^{-2d_{\mathrm{rel}}(s-1/2)}\\
 &\quad\cdot g_h\,\chi_L(e_L)^{-1}\psi_c(r_c),
 \end{split}
\]
where $g_h=1$ if $h$ is odd and
$g_h=-R_\zeta(\tau_v)^{-1}$ if $h$ is even.
The sign includes the unramified quadratic induction
constant and the scaling from $\psi_K$ to $\psi_c$.
Using $\omega_{\Pi_\lambda}(T)=-\lambda(T)$, all
uniformizer and absolute-value factors cancel.
The remaining sign is $(-1)^{h+1}g_h=\mathcal C_\zeta$,
and $\psi_c(r_c)^2=1$.
This proves \eqref{eq:strict-core-period-value} with
the complete refinement, including either possible
value of $R_\zeta(\tau_v)$.
\end{proof}

The next proposition allows $a_0=\ell-D<0$ in the same
quadratic restriction.  It supplies the projection needed when
the test conductor is at most half the top conductor.

\subsubsection{The quadratic projection and negative averaging depth}

\begin{proposition}[Reduction to a quadratic projection]
\label{prop:quadratic-projector-comparison}
Put $Q=q^2$ and
\[
 a_\kappa=\ell-D+\kappa,\qquad
 r_\delta=\ell-\delta+\kappa.
\]
The remaining averaging operator on $\Pi_\lambda$ is
\begin{equation}
 \mathsf P_{\lambda,\kappa}
 =Q^{-(n_L-\kappa)}
 \sum_{R\in T^{a_\kappa}\OO_K/T^{r_J}\OO_K}
 \psi_K(-T^{-h_0}R)\,
 \Pi_\lambda\!\begin{pmatrix}1&R\\0&1\end{pmatrix}.
 \label{eq:quadratic-projected-vector}
\end{equation}
The unit quotient is $U_K^{r_\delta}/U_K^\ell$.
The probability and counting factors contribute
$q^{-2\delta-\kappa}$.
At even top the remaining upper operator is exactly
$B_\xi(e_0^{-2})$; its dual quadratic coefficient and the
transverse factor give
\[
 q^{\iota_v} B_\xi(e_0^{-2})B_\eta(e_0^{-2})=1.
\]
The functional on the $\Pi_\lambda$ factor is
$\ell_{\lambda,0}$, with the normalization and quasi-character
specified in Lemma~\ref{lem:strict-core-local-bridge}.
With $\mathcal M_\ell$ normalized by
\eqref{eq:strict-core-period}, the resulting identity is
\begin{equation*}
 \sum_{z\in\mathcal Z}q^{\kappa\iota(z)}
  \psi_F(T^{-m}\mu_z)\mathcal B_zW_\eta(M_z)
 =q^{-2\delta-\kappa}
  \Gamma(e_H)^{-1}\eta(\Nm_{L/K}(e_H)^\sigma)^{-1}
  \mathcal M_\ell.
\end{equation*}
The two field-character factors equal $\chi_H(e_H)^{-1}$.
\end{proposition}

\begin{proof}
Put $r=r_\delta$, $d=d_{\mathrm{rel}}$, $k'=\ell-d$ and
$N_{\rm av}=2D+2n_L$. By Lemma~\ref{lem:short-gap-critical-support}
we may sum over $u=z^{-1}/b_*\in U_K^r/U_K^b$.
This entire set lies in the prescribed range of $\mathcal Z$.
Apply Proposition~\ref{prop:short-gap-semi-reduction} at each such
unit before evaluating any quadratic type operator. The remaining
flag roots are $n_R=L_Dn_+(R)L_D^{-1}$ with $R=M_S^{(t)}+Z$,
$S\in T^{a_0}\OO_K$ and $Z$ semilinear of depth at least $k'$.
We work in field-integral coordinates, with $w=u^{-1}$,
$j(w)=\diag_K(1,w)$ and $g=j(w)M_e^{-1}$.

\medskip\noindent\emph{Unit phase.}
Use the exact factorization $D_x=N_xJ_x$ of Step~1 of
Theorem~\ref{thm:finite-midpoint-evaluation} with $x=T^{-r}(u-1)$,
writing hats for transport back by $L_D$. Here we do not
assume $J_x\in H^1$. After removing $\widehat N_x$ on the left
we replace $\widehat J_x$ by $j(w)$ before $M_e^{-1}n_R$.
Indeed $C=\widehat J_xj(w)^{-1}-I$ has depth $b=r+\delta$
and lower block of depth at least $r+D=b+d$.
This follows from $H_x=P M_w^{(t)}P^{-1}$ with
$P\equiv p_t I\bmod T^\delta$, since $D_0$ has this congruence,
$V-I$ has depth at least $D$ and $X-t$ has depth $\delta$.

Moving $I+C$ to the right through $g n_R$ preserves its ordinary
trace character. For the high trace, $g$ commutes with $t$ and
$g^{-1}Cg$ still has lower depth at least $b+d$.
Replacing $n_R$ by $n_+(R)$ here costs depth $b+\ell>m$.
The multiplier part of $R$ commutes with $t$ and the semilinear
part pairs with the lower block only at depth $k'+b+d>m$.
For the low trace $M_e$ commutes with $c$ and $b+a_0>h_0$.
In the resulting trace we may use $\widehat J_x-j(w)$ for $C$:
the first high error, linear in $P/p_t-I$, vanishes by cyclicity
as in Step~1, the next has depth $2b>m$, and $b+r>h_0$.

The division phase from $\mu_z$ and $V$ is
$\psi_m(\operatorname{col}_X(u_{\mathrm{div}}(u-1)))$.
In combining the two traces of $\widehat N_x$ and $\widehat J_x$,
the product term in Step~1 now gives
$\psi_K(T^{-h}v(u+w))$: keep $x^2/u$ exactly, since
$u+w=T^{2r}x^2/u$. The block errors have depth at least
$2r+2\delta>m$ in the unscaled trace.
Subtracting the trace of $j(w)-I$ from that of $\widehat D_x-I$
leaves, in the argument of $\psi_m$,
\[
 \Tr_{K/F}((T^\delta v+T^D r_c)(w-1))
       +\operatorname{col}_X(u_{\mathrm{div}}(w-1)).
\]
The polynomial-division coefficient is
\[
 \begin{split}
 u_{\mathrm{div}}={}&T^{2\delta}(\Tr_{K/F}v)^2
       +T^D p_t\,r_c\\
 &+T^{D+\delta}v^\sigma\Tr_{K/F}(r_c)
       +T^{2D}\{\Tr_{K/F}(n_c)
                                      +N_{K/F}(r_c)\}.
 \end{split}
\]
Indeed in the product of the two quadratic factors of $\Phi_a$,
subtract $g(Z)$ from each factor before division (here $g(Z)$
denotes the polynomial of $X$). The product of the two linear
remainders contributes just its quadratic coefficient to the quotient.
Thus $\operatorname{col}_X(u_{\mathrm{div}}(u+w))$ contributes
$\psi_c(r_c(u+w))$, using $p_X\equiv p_t\bmod T^\delta$ and
$2r+2\delta>m$. Altogether the scalar before the coefficient
at $g n_R$, apart from the inverse generic weight, is
\[
 \psi_K(T^{-h}v(u-1))\,\psi_c(r_c(u-1)).
\]
The quadratic test contributes $\eta(b_*)^{-1}\xi(u)\zeta(u)^{-1}$
times its fixed residue coefficient.

\medskip\noindent\emph{Last digit at even top.}
Replace $u$ by $u(1+T^\ell\nu)$ and write $w'=(1+T^\ell\nu)^{-1}$.
Move $j(w')$ to the right. Put $Y=g^{-1}(j(w')-I)g$.
Conjugation by $n_R$ has the same effect on the type as conjugation
by $n(S)$. Indeed their difference on $Y$ starts at depth
$\ell+k'\ge b$, invisible to the low trace, and products with $Y$
have depth greater than $m$. In the high trace the shear of depth
$\ell$ contributes at most a commutator with $Y$ at degree $2\ell$,
of trace zero against $t$. For $n_+(R)$ the trace difference is
zero since $n_+(R)M_t n_+(R)^{-1}-M_t$ is strictly block upper
semilinear and $Y$ is $K$-linear. Here $M_t$ acts on both blocks.

The resulting $K$-linear operator gives $\xi(w')$ by determinant
and the ordinary $\lambda$ trace since $2\ell>h_0$.
Before conjugation by $n(S)$ its low phase is
$\psi_c(r_c(w'-1))$, as $M_e$ commutes with $M_c$.
The upper cross term at $\ell+a_0=h_0$ is
$T^{h_0}\overline{T^{-a_0}S}\nu$, since $g$ has scalar residue
over $K$. All further terms are deeper. The determinant cancels
the change of $\xi(u)$, the low phase cancels the $r_c$ variation,
and the $v$ variation cancels that of $\zeta$ since $\ell+r>h$.
Thus the full last-digit sum gives $Q$ and forces
$\overline{T^{-a_0}S}=0$. In either parity we now have
$S\in T^{a_\kappa}\OO_K$.

\medskip\noindent\emph{Upper contraction.}
Factor $g n_+(Z)g^{-1}=n_+(P')H$ with $H$ block lower triangular.
If $g$ and $g^{-1}$ have blocks $A,B,C_1,D_1$ and their primed
counterparts in row order, then
\[
 P'=AZD'_1(I+C_1ZD'_1)^{-1},\quad
 H_{21}=C_1ZC'_1,\quad H_{22}=I+C_1ZD'_1,\quad
 H_{11}=I+AZC'_1+P'H_{21}.
\]
Thus $P'$ has depth at least $k'$, $H-I$ has depth at least $\ell$
and $H_{21}$ has depth at least $\ell+d$.
On either side the conversion between flag and unsheared upper
roots of depth $k'$ costs an ordinary correction of depth
$D+k'=\ell+\delta$. Its linear trace is exactly the corresponding
generic correction: $D+2k'>m$, and passing through $g n(S)$
preserves this trace by $K$-linearity and $D+k'+a_\kappa>h_0$.
The linear trace of $n_+(Z)-I$ is also unchanged by $g$ since
$r+k'=h_0+1$. Consequently after removing the trace character
of $H-I$ from the middle operator, the only product phase is
\[
 \psi_F(T^{-m}\tr(M_t^{(t)}P'H_{21})).
\]
Here we use the ordered flag identity \eqref{eq:strict-core-ordered-flag}
for $S$. On support write $g n(S)=n(S')j_*$ with
$S'\in T^{a_\kappa}\OO_K$ and $j_*\in J_\lambda$ by
Lemma~\ref{lem:strict-core-local-bridge}, retaining $M_e^{-1}$
as a right field factor. Multiplication by $H$ does not change
support since $A_\ell$ is normalized by integral units.
Passing $H$ through $n(S')$ costs no character: the linear
high trace is invariant, $2\ell+a_\kappa>m$ and
$\ell+a_\kappa>h_0$.

At odd top the phase is one and $H$ is ordinary.
At even top write $T^{-k'}Z\bmod T=z_0\sigma$, $g_0=e_0^{-1}$,
$a=\bar p_t g_0 z_0$. Since
$\overline{T^{-d}C_1}=\bar p_t g_0^2$ and
$\overline{T^{-d}C'_1}=\bar p_t$, the two diagonal increments
at depth $\ell$ are $a\sigma$ and $(g_0/g_0^\sigma)a\sigma$,
and $T^{-2\ell}P'H_{21}$ reduces to $aa^\sigma$.
The phase is therefore $\Psi_K(\bar t aa^\sigma)$.
The principal part of $j_*$ acts trivially on the upper factor
after separating the determinant and lower type, and its field
residue acts by $g_0$. Thus \eqref{eq:quartic-tight-frame} gives
$qB_\xi(e_0^{-2})$ with the quadratic type operator intact.

The high field unit can now be removed from $M_e^{-1}n(S)$.
Indeed $M_{e_H}$ is scalar over $K$ modulo $T^D$.
Its commutator with $n(S)$ has determinant one and depth
$D+a_\kappa=b$. Its linear trace against $c$ vanishes since
$M_{e_H}$ commutes with $c$, and $D+2a_\kappa>h_0$.
It therefore gives the eigenvalue of
Lemma~\ref{lem:strict-core-high-unit}. The determinant twist
on the remaining factor is $\xi(w/N_L)$, giving precisely
$\zeta(N_L)^{-1}\zeta(u)^{-1}$ with the low test factor.
The free semilinear digits, last unit, frame and normalized
linear average give
\[
 q^{-N_{\rm av}}q^{2(D-\delta-\kappa)}Q^\kappa q^\kappa
 q^{2(n_L-\kappa)}=q^{-2\delta-\kappa}.
\]
The unnormalized last-unit factor occurs exactly once.
The remaining quadratic projection is
\eqref{eq:quadratic-projected-vector}; its Kirillov function is
$1_{U_K^\ell}$ by Lemma~\ref{lem:strict-core-kirillov}.

Finally, the determinant-one residue extension and the inverse refinement identify the quadratic upper factor with
the exact dual of the quartic one.
Lemma~\ref{lem:quartic-residue-contraction} gives the displayed
dual product, including the scalar-residue case.
The $e_H$ extraction retains its character and the corresponding
test factor $\eta(\Nm(e_H)^\sigma)^{-1}$.
These are the character factors and measures used in
Proposition~\ref{prop:strict-core-mellin}.
\end{proof}

\begin{proposition}[Quadratic restriction at negative averaging depth]
\label{prop:negative-depth-core-bridge}
Let $L/K/F$ and $\lambda,\xi,\zeta$ be as in
Definition~\ref{def:quartic-strict-gap-data}, and assume

\[
 \begin{gathered}
 m=2\ell-1,\qquad 0<h_0<h\le\ell-1,\qquad
 D=m-h_0,\quad d_{\mathrm{rel}}=h-h_0,\quad \delta=m-h,\\
 a_0=\ell-D,\qquad j_\lambda=\lceil h_0/2\rceil.
 \end{gathered}
\]
Thus $a_0<0$.  Put $E_L=M_{v+T^{d_{\mathrm{rel}}}c}$,
$g(u)=\diag_K(1,u^{-1})E_L^{-1}$ for $u\in\OO_K^\times$, and
$n_R=L_Dn_+(M_R^{(t)})L_D^{-1}$.

For every $R\in T^{a_0}\OO_K$, every unit $u$, and every vector
$w$ in the type space of $\Pi_\lambda$,
\begin{equation}
 W_{4,\iota_\lambda w}(g(u)n_R)
   =\xi(\det_Kg(u))W_{\lambda,w}(g(u)n(R)).
 \label{eq:negative-depth-core-row}
\end{equation}
With $Q=q^2$ and $\psi_c(R)=\psi_K(T^{-h_0}R)$, define
\[
 \mathsf P_{\lambda,0}=Q^{-(j_\lambda-a_0)}
   \sum_{R\in T^{a_0}\OO_K/T^{j_\lambda}\OO_K}
      \psi_c(-R)\Pi_\lambda(n(R)).
\]
The probability sums consequently satisfy
\begin{equation}
 Q^{-(j_\lambda-a_0)}\sum_R\psi_N(n_R)^{-1}
       W_{4,\iota_\lambda w}(g(u)n_R)
  =\xi(\det_Kg(u))W_{\lambda,\mathsf P_{\lambda,0}w}(g(u)).
 \label{eq:negative-depth-core-projector}
\end{equation}
For the basic pointed vector $v_{\lambda,0}$, the Kirillov function of
$\mathsf P_{\lambda,0}v_{\lambda,0}$ is $1_{U_K^\ell}$.
\end{proposition}

\begin{proof}
In the field-integral basis set
\[
 \begin{gathered}
 N_{12}=E_{12},\quad B_0=T^DN_{12},\quad
 L_D=\begin{pmatrix}I&0\\B_0&I\end{pmatrix},\\
 n_+(M_R^{(t)})=\begin{pmatrix}I&M_R^{(t)}\\0&I\end{pmatrix},\qquad
 n_R=L_Dn_+(M_R^{(t)})L_D^{-1}.
 \end{gathered}
\]
The multiplication symbol is suppressed in block formulas.
The odd-top types have
\[
 J_4=L^\times B_{j_\lambda}A_\ell,\qquad
 J_\lambda=L^\times B_{j_\lambda},\qquad
 \Lambda_\Gamma|_{J_\lambda}
       =(\xi\circ\det_K)\Lambda_\lambda.
\]
On $A_\ell$ the character is
$\theta(x)=\psi_F(\tr_F(\beta(x-I)))$, where
\[
 \beta=T^{-m}\diag(M_t^{(t)},M_t^{(t)})
       +T^{-h_0}\begin{pmatrix}0&M_{n_c}^{(t)}\\I&M_{r_c}^{(t)}\end{pmatrix}.
\]
Write $\iota_\lambda$ for the pointed quadratic embedding and $W_{4,\iota_\lambda w}$,
$W_{\lambda,w}$ for the basic compactly induced Whittaker functions attached
to a vector $w$ in the type space of $\Pi_\lambda$.
The matrix $g(u)$ has the block form
\[
 g(u)=\begin{pmatrix}A_g&B_g\\C_g&D_g\end{pmatrix}.
\]
Here $A_g,D_g$ are units, $v_K(C_g)=d_{\mathrm{rel}}$, $v_K(B_g)\ge d_{\mathrm{rel}}$,
and $\det_Kg$ is a unit.

First put $H=C_gR+D_g$.  A nonzero quadratic Whittaker coefficient requires $H$ to
be a unit: its lower row $(C_g,H)$ is the lower row of an
integral invertible type factor, up to left multiplication by
an element of the upper unipotent subgroup $N_K$ of
$\GL_2(K)$,
and $C_g\in T^{d_{\mathrm{rel}}}\OO_K$.

The quartic Whittaker function has the same necessary condition.  Suppose
$gn_R=nj_4$, with $n\in N_{\mathcal E}$ and $j_4\in J_4$.
The determinant forces the field factor of $j_4$ to be a
unit, so $j_4$ and $j_4^{-1}$ are integral.  Every entry of
$n$ has valuation at least $a_0$.  In the $L_D$-chart,
\[
 g'=L_D^{-1}gL_D,\qquad
 L_D^{-1}gn_RL_D=g'n_+(M_R^{(t)})
          \equiv gn_+(M_R^{(t)})\pmod{T^\ell M_4(\OO_F)}.
\]
The transformed type factor is integral and $K$-linear modulo
$T^\ell$, and its bottom row has a unit $K$-multiplier modulo
$T$.  The bottom diagonal flag root is $I+yN_{\rm fl}$, where
$\bar N_{\rm fl}$ is a nonzero nilpotent transverse to $k_2$.
If $v_F(y)<0$, the first negative coefficient of its product
with that type row is a nilpotent times a nonzero
$K$-multiplier; it cannot be $K$-linear.  Ordinary errors begin
at depth $\ell+a_0=h_0+1>0$.  Hence this diagonal flag root
is integral and invertible.  Its bottom row is primitive;
its first block is $C_g+O(T^D)$, so $H$ is a unit.  In
particular $v_K(R)\ge-d_{\mathrm{rel}}$.  Both sides of
\eqref{eq:negative-depth-core-row} vanish unless $H$ is a unit.

On this support use the exact Schur factorization
\[
 \begin{gathered}
 P_{\mathrm{Sch}}=(A_gR+B_g)H^{-1},\qquad E_g=\det_K(g)H^{-1},\\
 b_R=\begin{pmatrix}E_g&0\\C_g&H\end{pmatrix},\qquad
 gn_+(M_R^{(t)})=n_+(M_{P_{\mathrm{Sch}}}^{(t)})b_R.
 \end{gathered}
\]
The changes from $g$ to $g'$ are
\[
 \delta A_g=B_gB_0,\quad
 \delta C_g=D_gB_0+B_0A_g+B_0B_gB_0,\quad
 \delta D_g=B_0B_g.
\]
Their depths are at least $D+d_{\mathrm{rel}},D,D+d_{\mathrm{rel}}$, respectively.
Set
\[
 \delta H=\delta C_g R+\delta D_g,\quad H'=H+\delta H,
 \quad Q_0=(A'_gR+B_g)(H')^{-1},\quad \Delta=Q_0-P_{\mathrm{Sch}}.
\]
The displayed order of the factors is retained; $H'$ need
not be $K$-linear.  Write $\operatorname{val}$ for the minimum
of the entry valuations in this basis.  Since $R\in T^{-d_{\mathrm{rel}}}\OO_K$,
\[
 \operatorname{val}(\delta H)\ge\delta,\qquad
 \operatorname{val}(\Delta)\ge D-2d_{\mathrm{rel}},\qquad \operatorname{val}(P_{\mathrm{Sch}}),\operatorname{val}(Q_0)\ge-d_{\mathrm{rel}}.
\]
For
\[
 b'_R=\begin{pmatrix}A'_g-Q_0C'_g&0\\C'_g&H'\end{pmatrix}
\]
one has $g'n_+(M_R^{(t)})=n_+(Q_0)b'_R$ and $b'_R-b_R\in T^\delta M_4$.
It follows exactly that
\[
 gn_R=n_{Q_0}b_R\,j_0',\qquad
 j_0'=b_R^{-1}L_Db'_RL_D^{-1}\in A_\ell.
\]

It remains to compute its character.  Put
$\mathsf M_t=\diag(M_t^{(t)},M_t^{(t)})$, $j_0=b_R^{-1}b'_R$ and
$Z=b_R^{-1}(n_+(\Delta)-I)b_R$.  Then
\[
 (gn_+(M_R^{(t)}))^{-1}(g'n_+(M_R^{(t)}))=(I+Z)j_0,\qquad
 \tr_F(\mathsf M_tZ)=0.
\]
Cyclicity replaces the weighted trace of the left side
minus $I$ by that of $g^{-1}g'-I$.  Its linear commutator
has trace zero, and its quadratic term has depth at least
$2D>m$.  The product term must still be retained.  Its
exact trace is
\begin{equation*}
 \tr_F\bigl(\mathsf M_tZ(j_0-I)\bigr)
  =\tr_F\left(
    M_t^{(t)}E_g^{-1}\Delta\delta C_g
    +M_t^{(t)}H^{-1}C_gE_g^{-1}\Delta\delta H\right).
\end{equation*}
The two occurrences of the upper-left difference cancel.
Both contributions to
$\tr_F(\mathsf M_tZ(j_0-I))$ have
depth at least $2(D-d_{\mathrm{rel}})$, leaving valuation
$2(D-d_{\mathrm{rel}})-m=m-2h\ge1$ after the high pole.
Replacing $b'_R$ by $L_Db'_RL_D^{-1}$ adds a trace-zero linear
commutator and terms of depths at least $2D$ and
$D+\delta>m$.  The low pole is $h_0<\ell$.
Consequently $\theta(j_0')=1$.

The generic character is equally exact.  The lower-left
block of $L_D^{-1}\beta L_D$ is
\[
 T^{-h_0}p_t N_{12}+T^{D-h_0}M_{r_c}^{(t)}N_{12}
                +T^{2D-h_0}N_{12}M_{n_c}^{(t)}N_{12}.
\]
The last two terms paired with $Q_0$ are invisible, and
the first term paired with $\Delta$ leaves valuation
$D-2d_{\mathrm{rel}}-h_0=m-2h\ge1$.  Hence
$\psi_N(n_{Q_0})=\psi_c(P_{\mathrm{Sch}})$.  Substituting $R$ for
$P_{\mathrm{Sch}}$ in the same trace identity gives
$\psi_N(n_R)=\psi_c(R)$.

Finally, on the integral lower triangular Schur factor $b_R$,
the two basic
Whittaker functions satisfy
\[
 W_{4,\iota_\lambda w}(b_R)=\xi(\det_K b_R)W_{\lambda,w}(b_R).
\]
Indeed a quartic support factorization is integral, and its
two diagonal flag roots are the identity modulo $T^\ell$
by nilpotent/field transversality.  Its cross root is a
$K$-multiplier modulo $T^\ell$.  For an integral parameter
$R_{\mathrm{int}}$, converting $n_{R_{\mathrm{int}}}$ to $n_+(M_{R_{\mathrm{int}}}^{(t)})$ leaves an ordinary
factor with the same generic value $\psi_c(R_{\mathrm{int}})$.
The support cosets therefore agree; the type restriction
and the fixed pointed normalization give the equality of Whittaker functions for every $w$.  Combining it with the exact Schur
factorization proves \eqref{eq:negative-depth-core-row}.
The quotient and its probability are unchanged, proving
\eqref{eq:negative-depth-core-projector}.

For the last assertion, write
$\mathcal K_{\lambda,0}(y)=W_{\lambda,v_{\lambda,0}}(\diag(y,1))$.
The Kirillov projector is the character sum
\[
 Q^{-(j_\lambda-a_0)}\sum_R\psi_c((y-1)R)\mathcal K_{\lambda,0}(y).
\]
Orthogonality imposes
$v_K(y-1)\ge h_0+1-a_0=\ell$.  The basic Whittaker function $\mathcal K_{\lambda,0}$ is one
on this group because $\ell>h_0$.
\end{proof}

\begin{remark}
The proposition identifies the contribution of the $K$-linear
upper-root parameters to the quartic Whittaker function.
Proposition~\ref{prop:odd-half-semi-contraction} evaluates the
average over the semilinear parameters and supplies the factor
$q^{-2\delta}$.
At even top the ordinary Schur calculation remains valid
for $h\le\ell$ when the upper-root parameters begin at valuation
$\ell+1-D$: at $h=\ell$ this is $1-d_{\mathrm{rel}}$, so the ordinary
correction lies in $A_{\ell+1}$.  The additional middle
layer still acts through the Heisenberg representation.
\end{remark}

\begin{corollary}[The all-unit Mellin period]
\label{prop:half-break-all-unit-mellin}
Let $0<h_0<h\le\ell$, put $d_{\mathrm{rel}}=h-h_0$, and let $v_N$ be the
vector of $\Pi_\lambda$ with Kirillov function $1_{U_K^\ell}$, as in
Proposition~\ref{prop:negative-depth-core-bridge}.
Let $\mathcal M_\ell$ be the all-unit period
\eqref{eq:strict-core-period} for this vector.  Then it
satisfies
\begin{align*}
 \mathcal M_\ell={}&
 \omega_{\Pi_\lambda}(T)^{-d_{\mathrm{rel}}}\zeta(T)^{-2d_{\mathrm{rel}}}\psi_c(r_c)
 Q^{2d_{\mathrm{rel}}(s-1/2)}
 \eps_K(s,\Pi_\lambda\times\zeta,\psi_c)
 \notag\\
 ={}&\chi_L(e_L)^{-1}\mathcal C_\zeta.
\end{align*}
Here $\mathcal C_\zeta$ is the same refinement as in
\eqref{eq:strict-core-period-value}.
\end{corollary}

\begin{proof}
We use the exact Bruhat identity
\eqref{eq:strict-core-bruhat} and set
$v'=\Pi_\lambda(n(\beta_v))v_N$.
The original Mellin integral is again
\eqref{eq:strict-core-original-mellin}:
\[
 Z(s)=\psi_c(\beta_v)\vol(U_K^\ell).
\]
Indeed $\zeta$ is ordinary on $U_K^\ell$ and
$\zeta(y)=\psi_c(\beta_v(y-1))$ there, so its value
cancels the varying additive character.  This includes $h=\ell$.
The equality holds after every unramified twist of $\zeta$.

For a negative averaging depth, use the rank-two functional
equation to select the weighted dual annulus.  After the
substitution $y=x^{-1}$, its integral is
\[
 Z^\vee(s)=\int_{K^\times}
 W_{\lambda,v'}(w_2\diag(y,1))\zeta(y)|y|_K^{s-1/2}\,\mathrm{d}^\times y
 =\eps_K(s,\Pi_\lambda\times\zeta,\psi_c)Z(s).
\]
Both Euler factors are one.  The twist has Swan conductor
$2h$, and the scaling of $\psi_c$ makes its epsilon exponent
$2d_{\mathrm{rel}}$.  Replacing $\zeta$ by its unramified twist with value
$z$ at $T$ therefore multiplies the right side by $z^{2d_{\mathrm{rel}}}$.
Equality of Laurent coefficients proves that the weighted
dual annular integrals vanish away from $v_K(y)=2d_{\mathrm{rel}}$.
This assertion does not require pointwise annular support.

On the annulus $v_K(y)=2d_{\mathrm{rel}}$ put $y=T^{2d_{\mathrm{rel}}}/(uN_L)$.
The vector $v_N$ is fixed by $\diag(u_1,1)$ for $u_1\in U_K^\ell$;
the eigencharacter introduced by $n(\beta_v)$ is canceled by
$\zeta(u_1)$.  Thus the weighted integrand is constant on each
$U_K^\ell$ coset, whose measure is exactly the factor
$\vol(U_K^\ell)$ in $Z(s)$.
Substitution of \eqref{eq:strict-core-bruhat} proves the
asserted expression of the counting period through
$\eps_K(s,\Pi_\lambda\times\zeta,\psi_c)$.
The rank-two Gauss evaluation in
Proposition~\ref{prop:strict-core-mellin} applies without restricting
the averaging depth: $\omega_{\Pi_\lambda}(T)=-\lambda(T)$
cancels the uniformizer values, and the remaining sign is
$(-1)^{h+1}g_h=\mathcal C_\zeta$.  This gives
$\chi_L(e_L)^{-1}\mathcal C_\zeta$ with the original counting measure.
\end{proof}

\subsection{Local factors at and below the midpoint}

\begin{corollary}[Local comparison in the midpoint range]
\label{cor:midpoint-local-comparison}
Let $\pi_\Gamma$ and $\tau_\eta$ be the canonical representations
over $F$ attached to the data of Definition~\ref{def:quartic-strict-gap-data},
with $D\ge2\delta$ and $\ell\ge D+1$.  For every
$s\in\C$, $b_\psi\in F^\times$, one has
\[
 \eps_F(s,\pi_\Gamma\times\tau_\eta,\psi_m^{b_\psi})
 =\eps_F\!\left(
 s,\Ind_{W_L}^{W_F}\Gamma\otimes
       \Ind_{W_K}^{W_F}\eta,\psi_m^{b_\psi}\right).
\]
Their common value is
\[
 (-1)^\delta[\lambda(T)\zeta(T)^2]^{-\delta}
 q^{4\delta(s-1/2)}\mathcal C_\zeta
 \Gamma(e)^{-1}\eta(b_*)^{-1}
 \Gamma(b_\psi)^2\eta(b_\psi)^4|b_\psi|_F^{8(s-1/2)}.
\]
\end{corollary}
\begin{proof}
Lemma~\ref{lem:companion-vector-independence} identifies
the canonical vector for the current test polynomial.
Its averaging matrices are integral, so
Proposition~\ref{prop:strict-gap-rs-reduction} applies.
The supported residue has $\iota(z)=\iota_v$.
Insert the finite sum of Theorem~\ref{thm:finite-midpoint-evaluation}, equation~\eqref{eq:midpoint-full-finite-identity}, and use
\[
 \omega_4(T)^{-\delta}\omega_2(T)^{-2\delta}
 =(-1)^\delta[\lambda(T)\zeta(T)^2]^{-\delta}.
\]
This is \eqref{eq:strict-gap-full-galois-factor}.
The stated scaling in $b_\psi$ follows from the fixed
determinant and additive-character conventions.
\end{proof}

\begin{theorem}[Local comparison below the midpoint]
\label{thm:strict-short-comparison}
For the canonical representations and vectors of
Definition~\ref{def:quartic-strict-gap-data}, assume
$\delta<D<2\delta$ and $\ell\ge D+1$.
Then
\begin{equation*}
 q^{2\delta+\kappa}
 \sum_{z\in\mathcal Z}q^{\kappa\iota(z)}
  \psi_m(\mu_z)\mathcal B_zW_\eta(M_z)
   =\Gamma(e)^{-1}\eta(b_*)^{-1}\mathcal C_\zeta .
\end{equation*}
Consequently, with $\upsilon=\lambda(T)\zeta(T)^2$,
\begin{equation*}
 \begin{split}
 \eps_F(s,\pi_\Gamma\times\tau_\eta,\psi_m)
 ={}&(-1)^\delta\upsilon^{-\delta}
 q^{4\delta(s-1/2)}
 \Gamma(e)^{-1}\eta(b_*)^{-1}\mathcal C_\zeta\\
 ={}&\eps_F\left(
 s,\Ind_{W_L}^{W_F}\Gamma
       \otimes\Ind_{W_K}^{W_F}\eta,\psi_m\right).
 \end{split}
\end{equation*}
The equality holds for every spectral parameter and
every nontrivial additive character.  Together with the
midpoint-range calculation it covers every
$1\le\delta<D$ in this strict unramified tower.
\end{theorem}

\begin{proof}
In both parities Proposition~\ref{prop:quadratic-projector-comparison},
using Proposition~\ref{prop:short-gap-semi-reduction},
identifies the weighted finite sum with
\[
 q^{-2\delta-\kappa}\chi_H(e_H)^{-1}\mathcal M_\ell .
\]
We apply Proposition~\ref{prop:strict-core-mellin} and use
the identity of Lemma~\ref{lem:cross-norm-characters},
\[
 \chi_H(e_H)\chi_L(e_L)=\Gamma(e)\eta(b_*).
\]
This proves the asserted evaluation of the finite sum.
The integral reduction
\eqref{eq:strict-gap-full-rs-reduction} retains the central
factor
\[
 \omega_4(T)^{-\delta}\omega_2(T)^{-2\delta}
    =(-1)^\delta\upsilon^{-\delta},
\]
giving the asserted explicit formula for
$\eps_F(s,\pi_\Gamma\times\tau_\eta,\psi_m)$.
Proposition~\ref{prop:strict-gap-galois-phase} identifies it with
the arithmetic epsilon factor.  The automorphic Euler factors are one because
the two supercuspidal ranks are unequal, and the two
arithmetic Mackey constituents are ramified, so their
Euler factors are also one.
The determinant shell supplies the displayed all-$s$
power.  Replacing $\psi_m(x)$ by $\psi_m(b_\psi x)$,
$b_\psi\in F^\times$, multiplies both sides by
\[
 \Gamma(b_\psi)^2\eta(b_\psi)^4
       |b_\psi|_F^{8(s-1/2)}.
\]
This proves the stated additive-character extension.
The scope is the strict unramified tower specified here.
\end{proof}

In the half-break range, the scalar separation has depth at least
\(\ell\), so all its quadratic error terms are evaluated by the
ordinary character.  The upper-root parameters defining \(v_4\)
include matrices of negative valuation.  Since the top Swan
conductor is odd, the remaining semilinear coordinates pair
without a middle coordinate.

\subsubsection{Odd conductor and semilinear contraction}

\begin{proposition}[Semilinear contraction at odd conductor]
\label{prop:odd-half-semi-contraction}
We use the quasi-characters of Definition~\ref{def:quartic-strict-gap-data}
\(\Gamma=\lambda(\xi\circ N_{L/K})\) and
\(\eta=\xi^{-1}\zeta\), and suppose
\[
 m=2\ell-1,\qquad 0<h_0<h\le\ell-1,\qquad
 D=m-h_0,\quad \delta=m-h,\quad d_{\mathrm{rel}}=h-h_0=D-\delta.
\]
Put \(a_0=\ell-D<0\), \(j_\lambda=\lceil h_0/2\rceil\), and
\(n_L=j_\lambda-a_0=\lfloor D/2\rfloor\).
All generic characters and type extensions retain their
previous normalizations.

Let \(v_{\mathrm{type}}\) be the pointed quartic type vector and let \(v_4\)
be its companion ordinary projection.  For
\[
 g(u)=\diag_K(1,u^{-1})E_L^{-1},
 \qquad E_L=M_{v+T^{d_{\mathrm{rel}}}c},\qquad u\in\OO_K^\times,
\]
one has the identity of Whittaker functions
\begin{equation}
 W_{4,v_4}(g(u))
   =q^{-2\delta}\xi(\det_Kg(u))\,
                         W_{\lambda,v_N}(g(u)),
 \label{eq:odd-half-full-average}
\end{equation}
where
\[
 v_N=Q^{-n_L}
 \sum_{R_K\in T^{a_0}\OO_K/T^{j_\lambda}\OO_K}
       \psi_c(-R_K)\Pi_\lambda(n(R_K))v_{\lambda,0},
 \qquad \psi_c(x)=\psi_K(T^{-h_0}x).
\]
In particular its averaging measure is the original probability
measure, and its Kirillov function is \(1_{U_K^\ell}\).
\end{proposition}

\begin{proof}
Write \(N_{12}=E_{12}\) and
\(L_D=\left(\begin{smallmatrix}I&0\\T^DN_{12}&I\end{smallmatrix}\right)\).
The cross root is \(n_R=L_Dn_+(R)L_D^{-1}\).
The companion ordinary group has, in this chart, block depths
\((\ell,a_0;\ell+D,\ell)\).
Its ordinary Gaussian decomposition has upper factor \(n_+(R)\),
\(R\in T^{a_0}M_2(\OO_F)\), and remaining factor in \(A_\ell\).
Its intersection with the type has cross-root parameters
\[
                  T^\ell M_2(\OO_F)
                       +T^{j_\lambda}\operatorname{Mul}(\OO_K).
\]
Indeed an element of the intersection is integral, and its first
column forces the field factor into \(U_L^{j_\lambda}\); reduction modulo
\(A_\ell\) then leaves precisely the displayed $K$-linear root.
On this intersection the pointed type vector has the ordinary
character, by its prescribed $\psi_c$-character on
$n(T^{j_\lambda}\OO_K)$.
Consequently the projection is
\begin{equation}
 v_4=Q^{-D}Q^{-n_L}
 \sum_{R\in\mathcal R}\psi_N(n_R)^{-1}\pi_\Gamma(n_R)v_{\mathrm{type}},
 \quad
 \mathcal R=
 \frac{T^{a_0}M_2(\OO_F)}
 {T^\ell M_2(\OO_F)+T^{j_\lambda}\operatorname{Mul}(\OO_K)}.
 \label{eq:odd-half-original-vector}
\end{equation}
The ordinary group need not be integral in the field lattice.
The Gaussian decomposition proves the measure in
\eqref{eq:odd-half-original-vector} directly.  Each \(n_R\) is
a generic root, so this probability projection still has
Whittaker value one.

The integral splitting
\(\End_F(K)=K\oplus K\sigma\) writes
\(R=M_{R_K}^{(t)}+M_Y^{(t)}\sigma\).  The semilinear quotient has \(Q^D\)
elements.  Fix \(u,R_K\).
Write
\[
 g=\begin{pmatrix}A_g&B_g\\C_g&D_g\end{pmatrix},\qquad
 v_K(C_g)=d_{\mathrm{rel}},\quad v_K(B_g)\ge d_{\mathrm{rel}},
 \qquad g'=L_D^{-1}gL_D.
\]
Its first lower block is \(C'_g=M_{C_g}^{(t)}+O(T^D)\).

Support in \(N_{\mathcal E}J_4\) forces
\begin{equation*}
 R_K\in T^{-d_{\mathrm{rel}}}\OO_K,\qquad
 H_0=C_gR_K+D_g\in\OO_K^\times,\qquad
                         Y\in T^{\ell-2d_{\mathrm{rel}}}\OO_K.
\end{equation*}
To see the last assertion without truncating an inverse, write
the first lower block as \(C'_g=n_2j_{21}\).
The type block \(j_{21}\) is $K$-linear modulo \(T^\ell\).
Since \(\det n_2=1\), its leading K-depth is exactly \(d_{\mathrm{rel}}\).
Thus \(n_2=C'_gj_{21}^{-1}\) is $K$-linear modulo
\(T^{\ell-d_{\mathrm{rel}}}\).  A nonzero leading within-block flag root is a
nilpotent transverse to the residue multiplication field;
hence \(n_2\equiv I\pmod{T^{\ell-d_{\mathrm{rel}}}}\).
The second lower block is consequently $K$-linear modulo
\(T^{\ell-d_{\mathrm{rel}}}\), forcing the stated depth of \(Y\).
Bottom-row primitivity gives \(H_0\) a unit and then
\(v_K(R_K)\ge-d_{\mathrm{rel}}\).  Errors from the ordinary type start at \(\ell+a_0=h_0+1>0\); hence the support equations also exclude negative flag coefficients.

On this support put
\[
 H_R=C'_gR+D'_g,\qquad
 g'n_+(R)=n_+(Q_R)b_R,\qquad
 b_R=\begin{pmatrix}E_R&0\\C'_g&H_R\end{pmatrix},
 \qquad A_R=H_R^{-1}C'_g.
\]
Both diagonal blocks of \(b_R\) are integral and invertible.
For a late semilinear translation \(Z\) of depth at least
\(\ell-d_{\mathrm{rel}}\), Woodbury's identity gives the exact ordered quotient
\begin{equation}
 b_R^{-1}b_{R+Z}
 =
 \begin{pmatrix}
 (I+ZA_R)^{-1}&0\\
 A_R((I+ZA_R)^{-1}+I)&I+A_RZ
 \end{pmatrix}\in A_\ell.
 \label{eq:odd-half-late-schur}
\end{equation}
The change of the left upper root is
\(E_RZ(H_R+C'_gZ)^{-1}\), also of depth at least \(\ell-d_{\mathrm{rel}}\).
The generic character of this left root and the averaging
character \(\psi_N(n_Z)^{-1}\) are both one, since \(\ell-d_{\mathrm{rel}}-h_0=\ell-h>0\).
The low part of the ordinary character is trivial on
\eqref{eq:odd-half-late-schur}.  Every quadratic diagonal term
has depth at least \(2\ell>m\).  Therefore the weighted Whittaker
coefficient \(\psi_N(n_R)^{-1}W_{4,v_{\mathrm{type}}}(g n_R)\)
changes by precisely
\begin{equation}
       \psi_F\!\left(T^{-m}
               \tr\bigl(M_t^{(t)}[Z,A_R]\bigr)\right).
 \label{eq:odd-half-late-phase}
\end{equation}
It is the right quotient in \eqref{eq:odd-half-late-schur}
that lies in the ordinary subgroup. The left root is evaluated
by genericity.

Let \(a_K=H_0^{-1}C_g\), of depth \(d_{\mathrm{rel}}\).  Direct inversion gives
\[
 A_R=(I+a_KM_Y^{(t)}\sigma)^{-1}a_K+O(T^D).
\]
The error paired with a late \(Z\) has remaining valuation
\(D+\ell-d_{\mathrm{rel}}-m=\ell-h>0\).
Suppose the first nonzero early digit of \(Y\) has depth
\(r_\sigma\), where \(\ell-2d_{\mathrm{rel}}\le r_\sigma\le\ell-d_{\mathrm{rel}}-1\).
Choose \(Z=T^{m-2d_{\mathrm{rel}}-r_\sigma}M_z^{(t)}\sigma\).
The $K$-linear term \(a_K\) has zero \(t\)-commutator.
Every nonlinear term beyond \(a_KM_Y^{(t)}\sigma a_K\) gains at
least \(r_\sigma+d_{\mathrm{rel}}\ge\ell-d_{\mathrm{rel}}>0\).
Thus \eqref{eq:odd-half-late-phase} becomes exactly
\[
 \Psi_K\!\left(
   \bar t\,N_{k_2/k}(\overline{T^{-d_{\mathrm{rel}}}a_K})
        (z\bar Y^\sigma+\bar Yz^\sigma)\right).
\]
This is a nondegenerate alternating pairing on \(k_2\):
the expression in parentheses belongs to \(k\), and
\(\bar t+\bar t^\sigma\ne0\).
Summing its late \(k_2\)-coordinate annihilates that early digit.
The \(d_{\mathrm{rel}}\) distinct late coordinates annihilate all \(d_{\mathrm{rel}}\) early
coordinates.  Once they vanish, all remaining
\(Y\in T^{\ell-d_{\mathrm{rel}}}\OO_K/T^\ell\OO_K\) give the
same weighted Whittaker coefficient as \(Y=0\), by
\eqref{eq:odd-half-late-schur}.
There are exactly \(Q^{d_{\mathrm{rel}}}\) such terms.

The semilinear average of \eqref{eq:odd-half-original-vector}
therefore contributes
\[
                         Q^{-D}Q^{d_{\mathrm{rel}}}
                         =Q^{-\delta}=q^{-2\delta}.
\]
The $K$-linear quotient and its probability are unchanged.
Proposition~\ref{prop:negative-depth-core-bridge} identifies
that projected Whittaker function with the stated quadratic Whittaker function and gives its
Kirillov function \(1_{U_K^\ell}\).  This proves
\eqref{eq:odd-half-full-average}.
\end{proof}

\begin{theorem}[Local comparison at odd conductor]
\label{thm:odd-half-break-comparison}
Let $\pi_\Gamma$ and $\tau_\eta$ be the canonical representations
over $F$ with $m=2\ell-1$ and $0<h_0<h\le\ell-1$.
For $D=m-h_0$ and $\delta=m-h$, their finite coefficient satisfies
\begin{equation*}
 q^{2\delta}
 \sum_{z\in\OO_K^\times/U_K^\ell}
       \psi_m(\mu_z)\mathcal B_z\,W_\eta(M_z)
       =\Gamma(e)^{-1}\eta(b_*)^{-1}\mathcal C_\zeta.
\end{equation*}
Consequently the Rankin--Selberg factor of
\(\pi_\Gamma\times\tau_\eta\) agrees with its Weil factor
for every \(s\) and every nontrivial additive character.
\end{theorem}

\begin{proof}
We give the unit comparison also for the following even case
$h<\ell$. Write $w=u^{-1}$, $d=d_{\mathrm{rel}}$ and
$\delta=m-h\ge b$. In the factorization of
Proposition~\ref{prop:quadratic-projector-comparison} take arbitrary
units, keeping the upper product with $u+w=(u-1)^2/u$ exactly.
The same block and division identities apply: the errors now have
remaining valuations at least $2\delta-m,D+\delta-m,2D-m$,
all positive. The scalar before the action of
$\diag_K(1,w)M_e^{-1}$ is therefore
\[
 \psi_K(T^{-h}v(u-1))\,\psi_c(r_c(u-1)),
\]
provided the block $H_x=P M_w^{(t)}P^{-1}$ can be replaced by the
field multiplier. Here $P/p_t-I$ has depth at least $\delta$.
Both $H_x-M_w^{(t)}$ and $(M_w^{(t)})^{-1}H_x-I$ have zero
high trace to character precision by cyclicity of the linear
commutator and $2\delta>m$.

We justify the replacement in the presence of negative roots.
After removing the left generic factor, keep $\diag(I,H_x)$
in the $L_D$ chart through the semilinear sums. The lower row
of the field matrix in that chart is simply multiplied on the
left by $H_x$. Thus its support bounds are unchanged (it is a
unit multiplier modulo $T^\ell$), and $A_R=H_R^{-1}C'_g$
in \eqref{eq:odd-half-late-schur} is unchanged exactly.
The late left-root differences still have depth at least
$\ell-d>h_0$. This applies also to the even middle translation
below. Only the base $K$-linear root remains to be compared.

For this root use the Schur calculation of
Proposition~\ref{prop:negative-depth-core-bridge} with
$g=\diag_K(1,w)M_f^{-1}$, $f=e$ or $e_L$, and replace $g'$ there by
$\diag(I,H_x)L_D^{-1}M_f^{-1}L_D$.
The four block errors have depths at least
$(D+d,d+D;D,\delta)$, since $\delta+d=D$.
Thus for $v_K(R_K)\ge-d$ and unit pivot, the pivot error has
depth $\delta$ or greater, the upper quotient error has depth
at least $\delta-d>h_0$, and the lower triangular comparison
belongs to $A_\delta$. In the trace of $g^{-1}g'-I$ the shear
contributes a linear commutator with a $K$-linear multiplier
and the block change contributes the vanishing high trace
just computed. Mixed errors have depth at least $D+\delta$.
The two product terms of the Schur calculation have depths
at least $(\delta-d)+D$ and $d+(\delta-d)+\delta$, both $2\delta>m$.
The low trace is invisible since $\delta>h_0$. This proves
the replacement even on the middle type space, without
conjugating an ordinary error through an unbounded root.

The order-unit argument in Lemma~\ref{lem:strict-core-high-unit}
uses only preservation of the companion ordinary projector.
It applies at negative averaging depth and gives the eigenvalue
$\Gamma(e_H)$.

We use \(z'=zN_{L/K}(e_H)^\sigma\) and
\(u=(z'N_{L/K}(e_L))^{-1}\).
This is a bijection of the unit quotients.
The exact field labels, the preceding unit phase, and
\eqref{eq:odd-half-full-average} give
\begin{equation*}
 \sum_z\psi_m(\mu_z)\mathcal B_zW_\eta(M_z)
       =q^{-2\delta}\chi_H(e_H)^{-1}\mathcal M_\ell,
\end{equation*}
with the all-unit counting period of
Corollary~\ref{prop:half-break-all-unit-mellin}.
That corollary gives
\(\mathcal M_\ell=\chi_L(e_L)^{-1}\mathcal C_\zeta\).
Lemma~\ref{lem:cross-norm-characters} combines the two field
values and proves the asserted evaluation of the finite sum.

For the outer integral, the ordinary and generic right-root
calculation in Proposition~\ref{prop:strict-gap-rs-reduction}
still makes the original integral exactly \(C_0\).
The vector $v_4$ in \eqref{eq:odd-half-original-vector} is averaged
over upper-root matrices $n_R$ that need not preserve the
field-integral lattice.  The determinant valuation in the dual
integral must therefore be selected after integration.
The common quadratic approximation has distance \(h\) by the
grade calculation in the proof of Lemma~\ref{lem:absorbed-pair-conductor}
with \(e=1,\ r=h>h_0\). Thus \S\ref{sec:normal} gives pair
Swan \(4(m+h)\) independently of the comparison.
The local functional equation at $\psi_m$ makes the dual
Laurent polynomial a single power \(q^{4\delta s}\).
Comparison of its coefficients annihilates the other integrated shells.
On the retained shell the column volume is one and each unit
coset has measure \(C_0\), exactly as in the original quotient.
Thus the outer factor is
\[
 q^{4\delta(s-1/2)}q^{2\delta}
 \omega_{\pi_\Gamma}(T)^{-\delta}
 \omega_{\tau_\eta}(T)^{-2\delta}
 \sum_z\psi_m(\mu_z)\mathcal B_zW_\eta(M_z).
\]
Conductor information fixes only this power.  The displayed finite-sum identity and Lemma~\ref{lem:cross-norm-characters} give its coefficient
\(\chi_H(e_H)^{-1}\chi_L(e_L)^{-1}\mathcal C_\zeta\).
The unit and uniformizer identities in
Proposition~\ref{prop:strict-gap-galois-phase} now give the
Weil factor.  Additive covariance extends the equality to every
nontrivial additive character.
\end{proof}

At even top depth one semilinear middle coordinate remains after
summing the ordinary-character pairings of the semilinear
parameters.  The half-break inequality makes
all $K$-linear flag corrections ordinary, so this coordinate acts
on the two upper Heisenberg planes.  Its inverse
quadratic phase is needed in the contraction.

\subsubsection{Even conductor below the half break}

\begin{theorem}[Local comparison below half the even conductor]
\label{thm:even-strict-half-break-comparison}
Let $\pi_\Gamma$ and $\tau_\eta$ be the canonical representations
over $F$ with $m=2\ell$ and $0<h_0<h<\ell$.  Set
$D=m-h_0$ and $\delta=m-h$, and retain the field
quasi-characters and polynomial coefficients.  Then
\begin{equation}
 q^{2\delta+1}
 \sum_{z\in\OO_K^\times/U_K^{\ell+1}}
       q^{\iota(z)}
       \psi_m(\mu_z)\mathcal B_zW_\eta(M_z)
       =\Gamma(e)^{-1}\eta(b_*)^{-1}\mathcal C_\zeta.
 \label{eq:even-strict-half-full-finite-identity}
\end{equation}
The corresponding Rankin--Selberg and Weil factors agree
for every spectral parameter and every nontrivial additive
character.
\end{theorem}

\begin{proof}
Put \(a_0=\ell-D\), \(a_1=\ell+1-D\),
\(j_\lambda=\lceil h_0/2\rceil\), and
\(n_L=j_\lambda-a_0=\lfloor(D+1)/2\rfloor\).
The ordinary quadratic projection is
\[
 v_N=Q^{-(n_L-1)}
 \sum_{R_K\in T^{a_1}\OO_K/T^{j_\lambda}\OO_K}
       \psi_c(-R_K)\Pi_\lambda(n(R_K))v_{\lambda,0}.
\]
Its Kirillov function is \(1_{U_K^\ell}\).

The canonical vector $v_4$ is the normalized average
\[
 Q^{-D}Q^{-n_L}
 \sum_{R\in\mathcal R}
        \psi_N(n_R)^{-1}\pi_\Gamma(n_R)v_{\mathrm{type}},\qquad
 \mathcal R=
 \frac{T^{a_0}M_2(\OO_F)}
 {T^\ell M_2(\OO_F)+T^{j_\lambda}\operatorname{Mul}(\OO_K)}.
\]
The same cross-root Gaussian decomposition as in
\eqref{eq:odd-half-original-vector}, now followed by the middle generic projection, gives this averaging measure.
The pointed type vector is fixed with its generic character by
every cross root at depth \(\ell\); this is why the upper
modulus is \(T^\ell\), not \(T^{\ell+1}\).

Apply the unit comparison in the proof of
Theorem~\ref{thm:odd-half-break-comparison}, keeping the lower
row multiplier through the semilinear sums. The unfactored field
matrix has lower depth \(d_{\mathrm{rel}}\).
Hence \(H_0\) is a unit and
\[
 R_K\in T^{-d_{\mathrm{rel}}}\OO_K,\qquad
 R_\sigma\in T^{\ell-2d_{\mathrm{rel}}}\OO_K.
\]
Since \(a_0<-d_{\mathrm{rel}}\), the entire first averaging digit is zero.
Restricting the average to $R_1=0$ therefore gives
\(Q^{-2}=q^{-4}\) times the ordinary-character projection.
The polynomial unit \(e_H\) normalizes that ordinary projector,
and its action on \(v_{\mathrm{type}}\) is \(\Gamma(e_H)\).
Its scalar may now be extracted.  It has not been
extracted from the unreduced even generic vector.

After this extraction let
\[
 g(u)=\diag_K(1,u^{-1})E_L^{-1},\qquad
 g=\begin{pmatrix}A_g&B_g\\C_g&D_g\end{pmatrix},\qquad
 H_0=C_gR_K+D_g.
\]
Here \(C_g/T^{d_{\mathrm{rel}}}=\det_Kg\) exactly.  The negative-depth Schur calculation of Proposition~\ref{prop:negative-depth-core-bridge} gives an ordinary correction in \(A_{\ell+1}\):
\(\delta=m-h\ge\ell+1\), and both relevant residual traces
are positive.  Thus the average over the $K$-linear upper-root
parameters is identified with the vector $v_N$ defined at the start
of the proof, with the same normalized counting measure and character.

For the semilinear coordinates use the exact quotient
\eqref{eq:odd-half-late-schur}.  A late translation is now
ordinary when its depth is at least \(\ell-d_{\mathrm{rel}}+1\).
The earliest possible semilinear digit, at \(\ell-2d_{\mathrm{rel}}\),
has partner at depth \(\ell\).  This partner acts on
$v_{\mathrm{type}}$ through the generic character:
\[
 \pi_\Gamma(n_Z)v_{\mathrm{type}}=\psi_N(n_Z)v_{\mathrm{type}}
       \qquad\bigl(Z\in T^\ell M_2(\OO_F)\bigr).
\]
Translating $R$ by $Z$ therefore leaves the weighted vector
$\psi_N(n_R)^{-1}\pi_\Gamma(n_R)v_{\mathrm{type}}$ unchanged.
Its exact ordinary phase, however, is the same nondegenerate
pairing as in \eqref{eq:odd-half-late-phase}; consequently the
earliest digit must vanish pointwise.  No factor \(Q\) is
assigned to this absent quotient coordinate.

The next \(d_{\mathrm{rel}}-1\) early digits pair with the \(d_{\mathrm{rel}}-1\) late
digits at depths \(\ell-d_{\mathrm{rel}}+1,\ldots,\ell-1\).
They give \(Q^{d_{\mathrm{rel}}-1}\), leaving the single middle coordinate
\[
                  Y=T^{\ell-d_{\mathrm{rel}}}M_y^{(t)}\sigma,\qquad y\in k_2.
\]
Put \(a_K=H_0^{-1}C_g\) and
\(\alpha=\overline{T^{-d_{\mathrm{rel}}}a_K}\).
On the nonzero quadratic Whittaker coefficient, the integral Schur factor
\[
 b_0=\begin{pmatrix}\det_K(g)/H_0&0\\C_g&H_0\end{pmatrix}
\]
has scalar residue \(\bar H_0I_2\).
Indeed its lower-left residue is zero, and an unramified
quadratic field multiplier with zero lower entry is scalar.
Thus \(\alpha=\bar H_0\) and
\(\bar H_0^2=\overline{\det_Kg}\).

The middle quotient has diagonal blocks
\((I+Ya_K)^{-1}\) and \(I+a_KY\).
Its two semilinear coordinates are
\[
                  y\alpha^\sigma,\qquad \alpha y.
\]
The inverse quadratic term at depth \(2\ell=m\)
contributes exactly
\[
                  \Psi_K(\bar t\,N_{k_2/k}(\alpha y)).
\]
The lower block is ordinary, and all low traces are invisible.
Let \(\mathsf D_\xi\) and \(\mathsf S_\xi\) denote the normalized
operators, and let \(v_\xi\) be the pointed generic vector.
Writing \(a_{\mathrm{mid}}=\alpha y\), the two coefficients are
the ordered product of matrix coefficients
\[
 \Psi_K(\bar t\,N(a_{\mathrm{mid}}))
 \bigl\langle \mathsf D_\xi(a_{\mathrm{mid}})\mathsf S_\xi(\bar H_0)v_\xi,
                  v_\xi\bigr\rangle
 \bigl\langle \mathsf S_\xi(\bar H_0)\mathsf D_\xi(a_{\mathrm{mid}})v_\xi,
                  v_\xi\bigr\rangle.
\]
The first equality uses
\(\mathsf S_\xi(H)\mathsf D_\xi(yH^\sigma)=\mathsf D_\xi(Hy)\mathsf S_\xi(H)\).
The tight-frame identity
\eqref{eq:quartic-tight-frame} sums this product to
\[
                         q\,B_\xi(\bar H_0^2).
\]
Thus the tight-frame sum retains the full factor \(B_\xi(\bar H_0^2)\); neither matrix coefficient is replaced by its modulus.

The test middle character is the exact dual because
\(\Sw\zeta=h<\ell\).
Moreover \(\det_Kg=zN(e_H)^\sigma\), and
\(\overline{N(e_H)^\sigma}\in k^\times\).
The dual coefficient and the transverse factor give
\[
 q^{\iota(z)}
       B_\xi(\overline{\det_Kg})B_\eta(\bar z)=1.
\]
Thus the middle sum contributes precisely \(q\).

The original semilinear normalization and its remaining terms give
\[
                    Q^{-D}Q^{d_{\mathrm{rel}}-1}q=q^{-2\delta-1}.
\]
Setting the first $K$-linear digit of $R$ to zero removes one
quotient coordinate from the average.  Its original counting
weight is therefore \(Q^{-1}\) times the weight in the normalized
sum defining \(v_N\).  The final unit digit, in
\(U_K^\ell/U_K^{\ell+1}\), contributes the unnormalized factor \(Q\).
The weighted quadratic Whittaker function is invariant on that group because
\(h,h_0<\ell\).  These two factors cancel once, leaving
\(q^{-2\delta-1}\) times the all-unit period
\(\mathcal M_\ell\).

The all-unit operator comparison has positive remainders
\[
                    2\delta-m,\qquad D+\delta-m,\qquad 2D-m.
\]
Its exact inverse-unit identity and the \(e_H\)-label
therefore give
\[
 \sum_z q^{\iota(z)}
           \psi_m(\mu_z)\mathcal B_zW_\eta(M_z)
   =q^{-2\delta-1}\chi_H(e_H)^{-1}\mathcal M_\ell.
\]
Corollary~\ref{prop:half-break-all-unit-mellin} assumes only
\(h,h_0<\ell\) and the projected Whittaker function \(1_{U_K^\ell}\);
hence
\(\mathcal M_\ell=\chi_L(e_L)^{-1}\mathcal C_\zeta\).
Lemma~\ref{lem:cross-norm-characters} proves
\eqref{eq:even-strict-half-full-finite-identity}.

Finally use the original integral \(C_0\), the column volume
\(q\), and integrated determinant-shell extraction as in
Theorem~\ref{thm:odd-half-break-comparison}.
Only the exponent is taken from the independently known
conductor; the finite coefficient is the one just computed.
The central labels and additive covariance give the
stated local-factor comparison.
\end{proof}

At \(h=m/2\), the parabolic reference used below can have nonunit
pivots. Lemma~\ref{lem:quartic-reference-functional} evaluates their
contributions and proves the boundary comparison uniformly, including
the regular tame lower character.

\subsection{Absorption of the test character at the lower conductor}
\label{sec:quartic-smaller-residual}

\begin{definition}[Field characters and normalized Tate sums]
\label{def:absorbed-tate-sums}
Let \(F=k((T))\) have characteristic two, \(K/F\) and \(L/K\) be unramified quadratic extensions, and \(q=|k|, Q=q^2\). The additive characters are trace compatible and \(\psi_F\) has conductor \(T\OO_F\). For a ramified quasi-character \(\alpha\) of \(L^\times\) of Swan conductor \(j\ge0\), where \(j=0\) means nontrivial tame, put
\[
G_j(\alpha)=q^{-2(j+1)}
  \sum_{z\in\OO_L^\times/U_L^{j+1}}
       \alpha(z)^{-1}\psi_L(T^{-j}z).
\]
Thus
\begin{equation}
\eps_L(s,\alpha,\psi_L)
 =\alpha(T)^j q^{-4j(s-1/2)}G_j(\alpha).
\label{eq:absorbed-2}
\end{equation}
The value at \(T\) is part of every quasi-character throughout this note.
\end{definition}

\begin{lemma}[Absorption, including equal Swan conductors]
\label{lem:absorb-quadratic-test}
Suppose
\[
 \Gamma=\lambda(\xi\circ N_{L/K}),\qquad
 \eta=\xi^{-1}\zeta,\qquad
 0\le h=\Sw(\zeta)\le h_0=\Sw(\lambda)<m=\Sw(\xi).
\]
If \(h_0>0\), suppose the leading ordinary coefficient of \(\lambda\) lies outside \(k_2\); if \(h_0=0\), suppose \(\lambda\) is regular tame over \(K\). Define
\[
\lambda_* =\lambda(\zeta\circ N_{L/K}),\qquad
 \xi_* =\xi\zeta^{-1}=\eta^{-1}.
\]
Then
\[
\Gamma=\lambda_*(\xi_*\circ N_{L/K}),\qquad
 \Sw(\xi_*)=m,\qquad
 \Sw(\lambda_*)=h_0.
\]
The last label again has a leading coefficient outside \(k_2\), or is regular tame when \(h_0=0\). The canonical lower representation satisfies
\begin{equation}
\Pi_{\lambda_*}\simeq \Pi_\lambda\otimes(\zeta\circ\det_K).
\label{eq:absorbed-5}
\end{equation}
These are identities of labels and representations, including uniformizer values.
\end{lemma}

\begin{proof}
The first identity follows by multiplying the characters, without passage to a quotient. On the ordinary range for \(\lambda\), the norm of \(1+y\) is \(1+\Tr_{L/K}y+N_{L/K}y\); the norm term has depth greater than \(h_0\). A test label of Swan \(h<h_0\) changes no leading coefficient. When \(h=h_0>0\), its contribution is a scalar in \(k_2\), so the new leading coefficient is \(\bar c+\bar v\) with \(\bar c\notin k_2\). This cannot vanish or enter \(k_2\). When \(h_0=0\), the norm pullback is invariant under \(\Gal(L/K)\), so multiplying by it preserves regularity of the tame label. The top label loses only a strictly smaller conductor, proving its Swan assertion. Equation \eqref{eq:absorbed-5} is the independently established rank-two twist law. Its canonical uniformizer convention is consistent because
\(\omega_{\Pi_{\lambda_*}}(T)=-\lambda_*(T)=-\lambda(T)\zeta(T)^2\).
\end{proof}

\begin{definition}[Data for the absorbed comparison]
\label{def:absorbed-comparison}
For the comparison use Lemma~\ref{lem:absorb-quadratic-test} in the
matching family of Definition~\ref{def:matching-quadratic-families}(1).
Thus the leading residue of \(\xi\) is outside \(k\). Since \(h<m\),
\(\xi_*\) has the same leading residue, whose trace to \(k\) is nonzero.
Choose an ordinary coefficient \(T^{-m}t_*\) for \(\xi_*\), and set
\[
 p_*=t_*+t_*^\sigma\in\OO_F^\times,
 \qquad D=m-h_0.
\]
For \(h_0>0\), choose an ordinary coefficient
\(u_*=T^{-h_0}c_*\) for \(\lambda_*\), with \(\bar c_*\notin k_2\), and put
\[
e_H=p_*+T^Dc_*,\qquad
 \chi_H=\lambda_*\bigl((\xi_*/\xi_*^\sigma)\circ N_{L/K}\bigr).
\]
For \(h_0=0\), put \(u_*=0\) and \(e_H=p_*\), while retaining the same definition of \(\chi_H\). An auxiliary regular residue element used to form a cyclic basis in the tame case is not the ordinary coefficient \(u_*\).
\end{definition}

\begin{proposition}[The Weil factor in the absorbed comparison]
\label{prop:absorbed-weil-factor}
For the matching data of Definition~\ref{def:absorbed-comparison}, write
\[
 \Sigma_{\Gamma,\eta}
 =\Ind_{W_L}^{W_F}\Gamma
       \otimes\Ind_{W_K}^{W_F}\eta.
\]
Both its Euler factor and the Euler factor of its dual equal one. For every \(s\),
\begin{equation}
{
 \eps_F(s,\Sigma_{\Gamma,\eta},\psi_m)
 =(-1)^{m+1}\lambda_*(T)^{-D}q^{4D(s-1/2)}
   \chi_H(e_H)^{-1}\psi_L(u_*)G_{h_0}(\lambda_*).
 }
\label{eq:absorbed-7}
\end{equation}
For \(\psi_m^{b_\psi}(x)=\psi_m(b_\psi x)\), multiply \eqref{eq:absorbed-7} by
\begin{equation}
\Gamma(b_\psi)^2\eta(b_\psi)^4
       |b_\psi|_F^{8(s-1/2)}.
\label{eq:absorbed-8}
\end{equation}
\end{proposition}

\begin{proof}
Mackey decomposition gives
\begin{equation}
\Sigma_{\Gamma,\eta}
 \simeq\Ind_{W_L}^{W_F}\lambda_*
       \oplus\Ind_{W_L}^{W_F}\chi_H.
\label{eq:absorbed-9}
\end{equation}
The first character has Swan \(h_0\), and the second has Swan \(m\) and ordinary coefficient \(T^{-m}e_H\). Both are ramified. The first is nontrivial tame when \(h_0=0\). The two unramified degree-four induction constants are both \(-1\), and their product is one.

Put \(\alpha=\xi_*/\xi_*^\sigma\). It is trivial on \(F^\times\), and its leading coefficient is \(p_*\). For odd \(m\), the ordinary Tate evaluation gives
\[
G_m(\chi_H)=\chi_H(e_H)^{-1}\psi_L(u_*).
\]
For even \(m=2\ell\), retain the complete middle refinement. Write
\(\Psi_K(x)=(-1)^{\Tr_{k_2/\mathbb F_2}(\alpha_{\Psi} x)}\).
The selected scalar
\(\tau=(\alpha_{\Psi}\bar p_*)^{-1/2}\) lies in \(k\). Since \(\alpha\) is exactly trivial on \(F^\times\), its middle refinement at \(\tau\) is one. The label \(\lambda_*\) is ordinary on \(U_L^\ell\), because \(h_0<m\); therefore its contribution cancels exactly from the normalized middle function of \(\chi_H\). The norm expansion leaves
\[
 R_{\chi_H}(x)
 =R_\alpha(\Tr_{k_4/k_2}x)
       \Psi_K(\bar p_*N_{k_4/k_2}x).
\]
Proposition~\ref{prop:middle-norm-gauss} evaluates its normalized inverse sum as \(-R_\alpha(\tau)^{-1}=-1\). Hence
\begin{equation}
G_m(\chi_H)=-\chi_H(e_H)^{-1}\psi_L(u_*)
 \qquad(m\text{ even}).
\label{eq:absorbed-11}
\end{equation}
The calculation is valid throughout \(h_0<m\).

Both Mackey characters have uniformizer value \(\lambda_*(T)\). Equations \eqref{eq:absorbed-2}, \eqref{eq:absorbed-9}--\eqref{eq:absorbed-11} give at \(\psi_F\) the uniformizer factor \(\lambda_*(T)^{m+h_0}\) and the spectral factor \(q^{-4(m+h_0)(s-1/2)}\). The determinant of \eqref{eq:absorbed-9} has value \(\lambda_*(T)^2\) at \(T\); thus replacing \(\psi_F\) by \(\psi_m\) contributes \(\lambda_*(T)^{-2m}q^{8m(s-1/2)}\). This proves \eqref{eq:absorbed-7}. The determinant on arbitrary \(b_\psi\) is the factor in \eqref{eq:absorbed-8}, including its unit part.
\end{proof}

\begin{lemma}[The local type-conductor in the absorbed comparison]
\label{lem:absorbed-pair-conductor}
For the data of Definition~\ref{def:absorbed-comparison}, the common-approximation distance between the endo-classes of \(\pi_\Gamma\) and \(\tau_\eta^\vee\) is \(h_0\). Consequently their Rankin--Selberg Swan conductor is \(4(m+h_0)\), and its Artin conductor is \(8+4(m+h_0)\).
\end{lemma}

\begin{proof}
We give the distance calculation for the matching data of
Definition~\ref{def:matching-quadratic-families}, since the same
point occurs in the determinant annuli on both sides of the
minimal break. Write \(e=1\) for the unramified quartic field
and \(e=2\) for the period-two type. In the source chain put
\[
 n=em,\qquad b=\lfloor n/2\rfloor+1,\qquad
 r=\begin{cases}
       \max(h_0,h)&(e=1),\\
       \max(r_0,2h)&(e=2).
    \end{cases}
\]
We show that the distance is \(r/e\). Here we may use the labels
before absorption, so the dual test has label \(\xi\zeta^{-1}\).

Let \(\mathfrak A\) be the hereditary order on the source space
\(K^2\), with radical \(\frP\), and let
\(B_i=\frP^i\cap\End_K(K^2)\). Transfer the test to this order as
in \S\ref{sec:normal}. Write \(C=T^{-m}t\) for the ordinary
coefficient of \(\xi\), with \(t-t^\sigma\) a unit. Above grade
\(r\) both simple characters are the one for this approximation.
Indeed their common group there is
\[
 (1+B_{r+1})(1+\frP^{\max(b,r+1)}).
\]
On the first factor the lower labels are trivial and the action
is \(\xi\circ\det_K\). On the second both have ordinary coefficient
\(C\), since each lower term has grade at least \(-r\).
These are the centralizer and ordinary parts of the defining
simple characters. In particular the interior character on the
source is the lower one times \(\xi\circ\det_K\). For the transferred quadratic character the
centralizer determinant is the determinant on \(K^2\).
If \(r=0\) this already gives distance zero.

Let \(r>0\). Equality of the truncations including grade \(r\)
would give a conjugating unit \(g\in\mathfrak A^\times\) by the
common-order criterion of \S\ref{sec:normal}. Put
\[
 j=\max(b,r+1),\qquad a=n+1-j.
\]
On \(1+\frP^j\) trace duality gives
\(gC-Cg\in\frP^{1-j}\). Split \(g\) into its \(K\)-linear and
\(\sigma\)-semilinear parts. This splitting preserves each
lattice grade, since it is obtained from the commutator with
\(t\) by division by the unit \(t-t^\sigma\).
Thus the semilinear part has grade at least \(a\ge1\), and
\(g=g_0(1+Z)\) with \(g_0\in B_0^\times,\ Z\in\frP^a\).

For \(Y\in B_r\) the commutator is
\[
 (1+Z)(1+Y)(1+Z)^{-1}(1+Y)^{-1}
 \equiv 1+[Z,Y](1+Y)^{-1}\pmod{\frP^{r+2a}}.
\]
Here \(r+a\ge j\) and \(r+2a>n\), since \(r\ge1\) and \(r<n\).
The correction has trivial ordinary character by cyclicity of
trace and \(CY=YC\). Conjugation by \(g_0\) preserves both this
ordinary character and the determinant of the test on \(1+B_r\).
Consequently conjugacy would force equality on \(1+B_r\) itself,
even when \(r<b\).

Cancel \(\xi\circ\det_K\) there. In period one the residual
coefficient of the source at grade \(r\) is multiplication by
\(\bar c\notin k_2\) if \(r=h_0\), and zero otherwise. The test
coefficient is scalar, nonzero exactly when \(r=h\). Thus the
coefficients differ, including at equality, and the matrix trace
pairing separates them. In period two, if \(r=r_0\) the minimal
coefficient has exact grade \(-r\) and pairs nontrivially with
\(B_r/B_{r+1}\) by hereditary trace duality over \(K\). The test
is trivial after cancellation since \(2h<r\). If \(r=2h>r_0\)
only the test remains, nontrivially on a single diagonal entry
of depth \(h\). This excludes conjugacy in all cases and proves
the distance assertion.

In the absorbed case \(e=1\) and \(r=h_0\).

The test is minimal quadratic of level \(m\).
By the volume calculation of \S\ref{sec:normal},
\[
 \Sw(\pi_\Gamma\times\tau_\eta)
 =4\cdot2\cdot(m+h_0)/2=4(m+h_0).
\]
There is no unramified intertwining between unequal supercuspidal ranks, so the pair Artin conductor is its Swan conductor plus eight. Thus
\begin{equation}
a(\pi_\Gamma\times\tau_\eta)=8+4(m+h_0).
\label{eq:absorbed-0}
\end{equation}
\end{proof}

\subsubsection{The finite representation and the joint average}

\begin{lemma}[Exact joint average with the quadratic test]
\label{lem:upper-joint-average}
Let \(\mathsf A(Y)\), \(Y\in M_2(k)\), be the complete normalized rank-two middle representation, of dimension \(q\), with its prescribed central refinement. Let \(v\) be its unit generic vector, and use the complex conjugate representation for the test. If \(a/n_0=a_*a\) in \(k_2^\times\), then the average contributed by
\(\Omega\bigl(n(p)w_2\diag(a/n_0,1)\bigr)\) and
\(\overline{\mathsf S_{a_*a}}\) is
\begin{equation}
q^{-1}\frac1{q^4}\sum_{Y\in M_2(k)}
  \bigl(v^*\mathsf S_{a/n_0}\mathsf A(Y)v\bigr)
  \overline{\bigl(v^*\mathsf S_{a_*a}\mathsf A(Y)v\bigr)}
 =q^{-2}.
\label{eq:absorbed-17}
\end{equation}
The equality remains valid when the displayed quantity is multiplied by an arbitrary independent coefficient of the lower type.
\end{lemma}

\begin{proof}
The left \(n(p)\) is removed by \eqref{eq:absorbed-15}, and the off-diagonal factor gives \(q^{-1}\) by \eqref{eq:absorbed-14}--\eqref{eq:absorbed-15}. All ordinary scalars and all radical refinements in the two middle representations are exact inverses: the quartic upper-left ordinary block is the test block, and their diagonal field characters are \(\xi_*\) and \(\xi_*^{-1}\). Thus the test realizes the conjugate representation, including its action on the radical.

The Heisenberg representation is irreducible. Averaging \(\mathsf A(Y)vv^*\mathsf A(Y)^*\) over \(M_2(k)\) gives \(I/q\): averaging over its radical merely repeats each term, and the remaining Weyl operators span the full endomorphism algebra. Consequently the sum in \eqref{eq:absorbed-17}, before its exterior \(q^{-1}\), is
\(q^{-1}v^*\mathsf S_{a/n_0}\mathsf S_{a_*a}^*v=q^{-1}\).
This proves \eqref{eq:absorbed-17}, including its sign. The operation acts on the upper tensor factor only, so the lower coefficient is unchanged.
\end{proof}

\begin{lemma}[The signed lower finite sum]
\label{lem:lower-even-average}
Let \(\Pi=\Pi_{\lambda_*}\) over \(K\), with positive even lower Swan \(h_0=2e\), and let \(u_*=T^{-h_0}c_*\) as in Definition~\ref{def:absorbed-comparison}. We use a \(K\)-basis in which the residue multiplication matrix \(\bar G\) of \(c_*\) has \(\bar G_{11}=0\) and nonzero off-diagonal entries. We use the complete normalized operators \(\mathsf D_\lambda\) of
\eqref{eq:absorbed-18}, and let \(v_\lambda\) be the unit line fixed by \(\mathsf D_\lambda(yE_{12})\). Then
\begin{equation}
Q^{-2}\sum_{Z\in M_2(k_2),\ y\in k_2}
 v_\lambda^*\mathsf D_\lambda(Z)
                   \mathsf D_\lambda(yE_{11})v_\lambda=1.
\label{eq:absorbed-19}
\end{equation}
In particular,
\begin{equation}
\sum_{y\in k_2}v_\lambda^*\Pi(M_{c_*})^{-1}
           \mathsf D_\lambda(yE_{11})v_\lambda
 =-\psi_L(u_*)G_{h_0}(\lambda_*).
\label{eq:absorbed-20}
\end{equation}
\end{lemma}

\begin{proof}
Set \(Y=Z+yE_{11}\). The multiplier in \eqref{eq:absorbed-19} is
\(\Psi_K(y(\bar GY)_{11}+y^2\bar G_{11})\). Since \(\bar G_{11}=0\), orthogonality in \(y\) imposes \(Y_{21}=0\). Commutation with all upper-root operators makes the coefficient of \(\mathsf D_\lambda(Y)\) zero unless
\(Y\in k_2[\bar G]+k_2E_{12}\). Its intersection with \(Y_{21}=0\) consists of \(aI+wE_{12}\). Its coefficient is the complete radical scalar at \(aI\), times \(\Psi_K(\bar G_{21}aw)\). Summation in \(w\) eliminates every \(a\ne0\). The two surviving orthogonality factors are \(Q,Q\), cancelling \(Q^{-2}\). This proves \eqref{eq:absorbed-19} without evaluating or discarding the radical refinement.

The even Godement--Jacquet operator identity \eqref{eq:maximal-order-even-gj}, over \(K\), gives
\begin{equation}
\Pi(M_{c_*})^{-1}
 =\psi_L(u_*)\omega_\Pi(T^{-h_0})
       \eps_K(1/2,\Pi,\psi_K)
             Q^{-2}\sum_Z\mathsf D_\lambda(Z).
\label{eq:absorbed-21}
\end{equation}
Indeed put $S=\sum_Z\mathsf D_\lambda(Z)$.
In $SS^*$ the coefficient at a difference $X$ is the sum over
$Z$ of $\Psi_K(\tr(\bar G X Z))$, by the multiplier law.
This gives $SS^*=Q^4I$ since $\bar G$ is invertible.
The matrix coefficient calculation in
\eqref{eq:maximal-order-even-gj} applies to every vector and
dual vector on the type (the deeper congruence character is
scalar). It gives the operator $Q^{-2}S^*$ on the left of
$\Pi(T^{-h_0}M_{c_*})^{-1}$, apart from $\psi_L(u_*)$.
Multiplication by $Q^{-2}S$ gives \eqref{eq:absorbed-21}. The rank-two correspondence gives
\(\eps_K(1/2,\Pi,\psi_K)=-\lambda_*(T)^{h_0}G_{h_0}(\lambda_*)\), whereas
\(\omega_\Pi(T^{-h_0})=(-\lambda_*(T))^{-h_0}=\lambda_*(T)^{-h_0}\).
Substitute \eqref{eq:absorbed-19} into \eqref{eq:absorbed-21}. This proves \eqref{eq:absorbed-20}.
\end{proof}

\subsubsection{Evaluation at and below the lower conductor}

\begin{theorem}[Matched tests below or at the lower conductor]
\label{thm:quartic-smaller-residual}
For the matching data of Definition~\ref{def:absorbed-comparison}, the canonical quartic representation \(\pi_\Gamma\) and quadratic test \(\tau_\eta\) satisfy
\[
 L(s,\pi_\Gamma\times\tau_\eta)=L(s,\Sigma_{\Gamma,\eta})=1,
\]
and the same assertion holds for duals. Their epsilon factors are \eqref{eq:absorbed-7}--\eqref{eq:absorbed-8}. In particular the equality case \(h=h_0\) and the regular tame case \(h=h_0=0\) are included.
\end{theorem}

\begin{proof}
By Lemma~\ref{lem:absorb-quadratic-test} it suffices to use \(\eta=\xi_*^{-1}\). First suppose \(h_0>0\), and write
\[
\begin{gathered}
 a=t_*+T^Dc_*,\qquad X=t_*,\qquad
 g(Z)=(Z-X)(Z-X^\sigma),\\
 \rho=g(a)=T^D e_*,\qquad e_*=c_*(p_*+T^Dc_*),
\end{gathered}
\]
\[
B_\Phi=\Phi_a(X)=T^{2D}b_*,\qquad
 b_*=N(c_*)N(p_*+T^Dc_*)^\sigma.
\]
The residue of \(e_*\) has degree two over \(k_2\), so
\((1,a,e_*,ae_*)\) is an integral basis. Its change from the split \(K\)-basis \((1,X,e_*,Xe_*)\) has depth \(D\). The cyclic basis \((1,a,\rho,a\rho)\) stretches its second block by \(T^D\).

Put \(m=2\ell-1+\kappa\), \(\kappa\in\{0,1\}\),
and \(b=\ell+\kappa\). For \(h_0=2e-1\) the lower cutoff is
\(e\); for \(h_0=2e\) the representation and character cutoffs
are \(e,e+1\). We use the compact type, its normalized middle
operators, and the value-one projected vector constructed in
Lemma~\ref{lem:integral-unramified-companion-vector}.

The complete uniformizer convention is
\[
\omega_{\pi_\Gamma}(T)=-\Gamma(T),\qquad
 \omega_{\Pi_{\lambda_*}}(T)=-\lambda_*(T).
\]
Equivalently the inducing field labels are \(\widehat\Gamma=\nu_4\Gamma\) and \(\widehat\lambda_*=\nu_4\lambda_*\), where \(\nu_4(T)=-1\) and \(\nu_4\) is trivial on units. This is the conversion to the inducing characters of Section~\ref{sec:essentially-tame}.

On the dual determinant annulus \(v_F(\det g)=-4D\), the outer functional equation contributes
\begin{equation}
q^{4D(s-1/2)}q^{2D+\kappa}
          \omega_{\pi_\Gamma}(T)^{-D}
          \omega_{\tau_\eta}(T)^{-2D}.
\label{eq:absorbed-27}
\end{equation}
The column volume is \(q^\kappa\), and the same quotient measure occurs in both integrals. At odd top the original integral is its positive quotient volume. At even top the middle quotient contributes \(q^3\) cosets; it may equally be written as \(q^3\) times the uniform average over \(M_2(k)\), since the upper generic line has \(q\) elements and the two characters cancel there. Formula \eqref{eq:absorbed-0} makes the integrated dual Laurent polynomial a single annulus; it does not evaluate the coefficient being computed here.

The initial relative-unit restriction. If \(D\ge\ell\), retain all unit classes. If \(D<\ell\), the relative field unit belongs to \(U_K^{\ell-D}\). Put \(d_{\min}=\ell-D>0\), and write \(L_{u_{\mathrm{rel}}}=\diag(M_{u_{\mathrm{rel}}},I)\). The exterior shear begins at depth \(d_{\min}\), and \(d_{\min}\le e\). Suppose that the relative unit first differs from one at depth \(i<d_{\min}\). At that first grade, the conjugated matrix
\[
 M_{e_*}^{-1}L_{u_{\mathrm{rel}}}n_+(S)M_{e_*}
\]
has zero lower-left block and diagonal blocks \((0,M_{\bar u})\), with \(\bar u\ne0\). Its determinant makes the field factor a unit. The unipotent factor is integral because the remaining type factor preserves the integral lattice. Evaluation at the first basis vector puts both increments at depth \(i\). Below depth \(e\), the type factor contributes only a field increment \(a_{\mathrm{fld}}+b_{\mathrm{fld}}e_*\). Its lower-left block forces \(b_{\mathrm{fld}}=0\), and the zero first diagonal block forces \(a_{\mathrm{fld}}=0\). The second block would then be a nonzero multiplication-field matrix which is strictly upper triangular, an impossibility. Reducing these block equations modulo $T$ first excludes
\(u_{\mathrm{rel}}\not\equiv1\pmod T\). Therefore
\(u_{\mathrm{rel}}\in U_K^{\ell-D}\).

Support of the upper shear. The polynomial transport used here has no omitted generic phase. In the cyclic basis write
\[
 R=M_\rho=\begin{pmatrix}0&M_{B_\Phi}V\\I&U_{\mathrm{cyc}}\end{pmatrix},
 \qquad V=I+u_1E_{12},\qquad (U_{\mathrm{cyc}})_{21}=u_1.
\]
The exact product is
\[
 P_0(M_{u_{\mathrm{rel}}/B_\Phi})
 =\begin{pmatrix}I&U_{\mathrm{cyc}}\\0&V\end{pmatrix}
        R^{-1}L_{u_{\mathrm{rel}}}.
\]
The upper factor has generic character one, since its two simple-root entries sum to \(u_1+u_1=0\). Let the integral matrix of \(e_*\) be
\(\left(\begin{smallmatrix}0&U\\I&V_0\end{smallmatrix}\right)\), with \(U\) a unit. After this transport and right multiplication by the type element \(e_*\), the argument has the form
\(e_*^{-1}L_{u_{\mathrm{rel}}} n_+(S)e_*\). If it equals \(nC_J\), its lower block equations are
\begin{equation}
U^{-1}M_{u_{\mathrm{rel}}}S=n_{22}(C_J)_{21},\qquad
 U^{-1}M_{u_{\mathrm{rel}}}U=n_{22}\bigl((C_J)_{22}-(C_J)_{21}V_0\bigr).
\label{eq:absorbed-29}
\end{equation}
The determinant forces the type factor to be integral.

The second parenthesis is therefore integral and has unit determinant, because \(\det n_{22}=1\). It follows first that \(n_{22}\) is integral and then from the first equation that \(S\) is integral. Modulo \(T^\ell\), its blocks are \(K\)-multipliers. Consequently \(n_{22}\equiv I\pmod{T^\ell}\): a nonidentity upper unipotent cannot be a multiplication-field unit. The first equation forces \(S\) integral and \(K\)-linear modulo \(T^\ell\). When \(D<\ell\), all increments already have depth \(\ell-D\); their change of basis costs the missing \(D\) digits. Evaluating on the first vector puts the field component at the same depth, since the lower congruence cutoff is at least \(\ell-D\). Thus \eqref{eq:absorbed-29} is valid at the same precision in that case as well. For even top, a middle \(M_2(k)\)-representative is removed only after the second equation has proved integrality, and disappears modulo \(T^\ell\).

At odd top the resulting \(K\)-linear shears have parameter modulo \(T^b\), starting at \(\max(b-D,0)\); at even top the modulus is \(T^\ell\), starting at \(\max(\ell-D,0)\). For clarity retain the whole right parameter $j$ in
$M_{B_\Phi}^{-1}j$, where $j$ ranges over
$\OO_K^\times\mathsf K_\ell^{(2)}$ modulo $\mathsf K_b^{(2)}$,
with the uniform middle average at even top. The transport above
puts $L_j=\diag(j,I)$ immediately before the shear.
The same lower block equations with $j$ in place of
$M_{u_{\mathrm{rel}}}$ give the stated support, since $j$ is a
multiplier modulo $T^\ell$. One may restrict to the integral
multiplier shears $S=M_w$ modulo $T^\ell$ before any further
averaging.

Put $i=e$ for $h_0=2e-1$ and $i=e+1$ for $h_0=2e$.
For $z\in U_K^i$ reindex the pair by
\[
 (j,M_w)\longmapsto(jM_z,M_{z^{-1}w}).
\]
This preserves the counting measure, including the initial unit
restriction. Indeed $L_{jM_z}n_+(M_{z^{-1}w})=
L_j n_+(M_w)L_{M_z}$. The right scalars $\xi_*(z)$ and
$\eta(z)$ cancel by \eqref{eq:absorbed-26}. Changes of lift on
the right modulo $\mathsf K_b^{(2)}$ also cancel, since the
upper-left coefficient is $X$ and an integral shear changes by
a root of depth at least $b>h_0$ whenever $D\ge\ell$, or of
depth at least $b+\ell-D=h_0+1$ otherwise.
Thus only the change of inverse generic weight remains.
Writing $z^{-1}=1+T^i y$ it is
\[
 \psi_F\bigl(T^{i-h_0}\Tr_{K/F}(yw)/p_*\bigr).
\]
Here $y$ runs uniformly modulo $T^{b-i}$ and the pairing is
well defined since $b+v_K(w)>h_0$. Its annihilator is
$w\in T^{h_0+1-i}\OO_K=T^e\OO_K$. For \(D<\ell\), the relevant length identities are \(e-(\ell-D)=b-e\) at odd lower Swan and \(e-(\ell-D)=b-e-1\) at even lower Swan. At even top the final scalar unit digit is in the radical of the middle \(M_2(k)\)-quotient, so the averaging is performed in the combined unit and middle quotient; it is not counted twice. These shears now act by the exact generic character and cancel their probability weights.

With the shear removed, the lower-left equation in \eqref{eq:absorbed-29} is zero. Modulo \(T^e\), the type factor comes from multiplication by \(a_0+b_0e_*\); its lower-left entry forces \(b_0=0\). The first diagonal block then forces \(a_0=1\), and the second forces \(u_{\mathrm{rel}}\equiv1\pmod{T^e}\). This proves the final unit restriction, rather than inferring it from conductors.

The even top average. Put \(n_0=N_{k_4/k_2}(\bar e_*)\). The unit offset has residue \(a_*=n_0^{-1}\): indeed
\[
 \frac{N(e_*)}{B_\Phi/T^{2D}}
   =\frac{f(X^\sigma)}{f(X^\sigma)^\sigma},\qquad
 f(Z)=N_{L/K}(Z-a),
\]
and \(\overline{f(X^\sigma)}=\bar p_*^2\in k^\times\). In the split residue basis,
\[
 M_{\bar e_*}^{-1}\diag(u_{\mathrm{rel}},1)
   =n(\Tr\bar e_*)w_2
              \diag(u_{\mathrm{rel}}/n_0,1).
\]
An increment of depth \(\ell\) acts ordinarily on the lower type. Its complete ordinary scalar cancels against the quadratic test, since the upper-left coefficient is \(X\). Mixed products with a lower middle increment are invisible because \(\ell+e>h_0\). Consequently the normalized upper operators act on the upper tensor factor alone, leaving the entire lower coefficient unchanged. Thus Lemma~\ref{lem:upper-joint-average} gives the exact factor \(q^{-2}\), independently of the lower coefficient. The factor \(q^3\) of middle cosets has already been identified above. 

The total exponent of $q$, outside the lower middle sum when it exists,
is zero in each parity. If $m$ and $h_0$ are odd, it is
\[
 2D-4D+2(b-e)+2(b-e)=0.
\]
If $m$ is odd and $h_0$ is even, it is
\[
 2D-4D+2(b-e)+2(b-e-1)=0.
\]
If $m$ is even and $h_0$ is odd, it is
\[
 2D+1-4D+2(\ell-e)+2(\ell-e)+3-2=0.
\]
If $m$ and $h_0$ are even, it is
\[
 2D+1-4D+2(\ell-e)+2(\ell-e-1)+3-2=0.
\]
At odd lower Swan the remaining coefficient is the scalar of the one-dimensional lower type. At even lower Swan, Lemma~\ref{lem:lower-even-average} gives the sum \eqref{eq:absorbed-20}, multiplied by \(\lambda_*(e_H)^{-1}\); multiplication by \(e_H/p_*\in U_L^1\) has its scalar lower action. Combining the norm characters with the test gives
\begin{equation}
\eta(B_\Phi)^{-1}\omega_{\pi_\Gamma}(T)^{-D}
       \xi_*(N(e_*))^{-1}\lambda_*(e_H)^{-1}
 =(-1)^D\lambda_*(T)^{-D}\chi_H(e_H)^{-1}.
\label{eq:absorbed-32}
\end{equation}
For odd \(h_0\), multiply \eqref{eq:absorbed-32} by
\(\lambda_*(c_*)^{-1}=\psi_L(u_*)G_{h_0}(\lambda_*)\); its sign is \((-1)^D=(-1)^{m+1}\). For even \(h_0\), multiply by \eqref{eq:absorbed-20}; its sign is \((-1)^{D+1}=(-1)^{m+1}\). This proves \eqref{eq:absorbed-7} for every positive \(h_0\), including both top parities.

Regular tame lower label. The lower compact type is the Green cuspidal representation \(\varrho_{\lambda_*}^{\mathrm{fin}}\) of \(\GL_2(k_2)\), inflated to \(K^\times\GL_2(\OO_K)\); its central uniformizer value is \(-\lambda_*(T)\). Choose a constant \(w\in k_4\setminus k_2\) only to form the cyclic coefficient \(a=t_*+T^m w\). Then \(e_*=w(p_*+T^mw)\) has regular residue. The split generic character is
\(\psi_0(z)=\Psi_K(z/\bar p_*)\). All \(q^{2b}\) integral field shears at odd top, or \(q^{2\ell}\) at even top, act with their generic character. The remaining unit lifts have sizes \(q^{2(b-1)}\) and \(q^{2(\ell-1)}\), respectively. The total powers are
\[
2m-4m+2b+2(b-1)=0,
 \qquad
 2m+1-4m+2\ell+2(\ell-1)+3-2=0.
\]
The even factor is again exactly Lemma~\ref{lem:upper-joint-average}.

Let \(\mathcal B_\Phi\) be the finite Bessel function of \(\varrho_{\lambda_*}^{\mathrm{fin}}\), normalized to have identity value one. Its rank-one generic projector gives
\begin{equation}
\sum_{v\in k_2^\times}\mathcal B_\Phi
       \begin{pmatrix}0&1\\v&0\end{pmatrix}
 =-Q^{-1}\sum_{z\in k_4^\times}\lambda_*(z)^{-1}
                 \psi_0(\Tr_{k_4/k_2}z)
 =-\lambda_*(\bar p_*)^{-1}G_0(\lambda_*).
\label{eq:absorbed-34}
\end{equation}
The projector is \(Q^{-1}\sum_x\psi_0(-x)\tr\varrho_{\lambda_*}^{\mathrm{fin}}(g n(x))\). At \(g=\left(\begin{smallmatrix}0&1\\v&0\end{smallmatrix}\right)\), its characteristic polynomial has trace \(vx\) and norm \(v\). The Green character vanishes on distinct split eigenvalues; it is \(-\lambda_*(z)\) on a nonscalar Jordan class and \(-\lambda_*(z)-\lambda_*(z^Q)\) on a nonsplit regular class. Each \(z\in k_4^\times\) therefore occurs once at \(v=N(z),\ x=\Tr(z^{-1})\). Substitution \(z\mapsto z^{-1}\) proves \eqref{eq:absorbed-34}, including the sign and the absence of an additional \(Q-1\).

The upper unipotent in the Bruhat factorization of \(M_{\bar e_*}^{-1}\diag(u_{\mathrm{rel}},1)\) contributes \(\Psi(\Tr_{k_4/k}w)\). The norm ratio expands as
\[
 \frac{N(e_*)}{B_\Phi/T^{2m}}
 =1+T^m\frac{\Tr_{k_4/k}w}{p_*}
       \pmod{T^{m+1}},
\]
whose \(\xi_*\)-value is the same sign. These two signs cancel. The remaining central factor is \((-\lambda_*(T))^{-m}\). Equation \eqref{eq:absorbed-34} consequently gives
\[
 (-1)^{m+1}\lambda_*(T)^{-m}
                 \lambda_*(p_*)^{-1}G_0(\lambda_*),
\]
which is \eqref{eq:absorbed-7}, since \(u_*=0\) and \(\chi_H(p_*)=\lambda_*(p_*)\). This proves the tame case.

The pair Euler factors are one because the supercuspidal ranks are unequal. Combining \eqref{eq:absorbed-27} with the conductor of Lemma~\ref{lem:absorbed-pair-conductor} and the evaluated coefficient gives the spectral factor in Proposition~\ref{prop:absorbed-weil-factor}, equation~\eqref{eq:absorbed-7}. The central characters give \eqref{eq:absorbed-8} on the automorphic side as well.
\end{proof}

\begin{corollary}[Regular tame lower labels below half the top conductor]
\label{cor:tame-strict-half-break-comparison}
Let $L/K/F$ be the unramified tower of degrees two and two in
characteristic two.  Let $\lambda:L^\times\to\C^\times$ be
regular tame over $K$, and let $\xi,\zeta:K^\times\to\C^\times$
be quasi-characters with
\[
 m=\Sw(\xi)>0,\qquad 0<h=\Sw(\zeta)<m/2.
\]
Assume that the leading residue of $\xi$ lies outside $k$, and put
\[
 \Gamma=\lambda(\xi\circ N_{L/K}),\qquad \eta=\xi^{-1}\zeta .
\]
Let $\pi_\Gamma$ be the canonical quartic representation, let
$\rec_{2,F}(\tau_\eta)=\Ind_{W_K}^{W_F}\eta$, and put
$\Sigma_\Gamma=\Ind_{W_L}^{W_F}\Gamma$.  Then
\[
 \begin{aligned}
 L(s,\pi_\Gamma\times\tau_\eta)
   &=L(s,\Sigma_\Gamma\otimes\Ind_{W_K}^{W_F}\eta)=1,\\
 \eps(s,\pi_\Gamma\times\tau_\eta,\psi)
   &=\eps(s,\Sigma_\Gamma\otimes\Ind_{W_K}^{W_F}\eta,\psi)
 \end{aligned}
\]
for every $s$ and every nontrivial additive character $\psi$.
\end{corollary}

\begin{proof}
Relative to Theorems~\ref{thm:odd-half-break-comparison}
and~\ref{thm:even-strict-half-break-comparison}, put $m=2\ell-1+\kappa$, $\kappa\in\{0,1\}$, and
\[
 D=m,\qquad d_{\mathrm{rel}}=h,\qquad
 \delta=m-h,\qquad j_\lambda=0.
\]
The lower type is the finite Green cuspidal representation,
inflated to
$J_\lambda=K^\times\GL_2(\OO_K)$.
Choose a regular constant $c_{\mathrm{aux}}\in k_4\setminus k_2$
only to form the cyclic basis with coefficient
$t+T^mc_{\mathrm{aux}}$; it is not a positive-depth ordinary
coefficient of $\lambda$.
The lower generic character is $\psi_K$.
The normalized finite generic vector has Kirillov restriction
$1_{U_K^1}$, and its probability average
\[
 Q^{-(\ell-1)}
 \sum_{R\in T^{1-\ell}\OO_K/\OO_K}
       \psi_K(-R)\Pi_\lambda(n(R))v_{\lambda,0}
\]
has Kirillov function $1_{U_K^\ell}$.
This follows by character orthogonality on the indicated quotient.

In the notation of the two cited proofs,
$C'_g=M_{C_g}^{(t)}+O(T^D)$ has $K$-depth $h<\ell$.
A compact-support factorization gives
$C'_g=n_{22}j_{21}\pmod{T^\ell}$, where $j_{21}$ is
$K$-linear modulo $T^\ell$.
Since $\det n_{22}=1$, its determinant forces $j_{21}$ to
have $K$-depth $h$.
Exact inversion then makes $n_{22}$ integral and $K$-linear
modulo $T^{\ell-h}$.
An upper unipotent field multiplier fixes $1$, so
$n_{22}\equiv I\pmod{T^{\ell-h}}$.
The second lower block is consequently $K$-linear to that
precision, giving
\[
 R_\sigma\in T^{\ell-2h}\OO_K.
\]
Its semilinear contribution has positive depth $\ell-h$.
Bottom-row primitivity makes $H_0=C_gR_K+D_g$ a unit,
and hence $R_K\in T^{-h}\OO_K$.

At even top the initial averaging depth is $-\ell$.
Both $-h$ and $\ell-2h$ are strictly larger than $-\ell$,
so the entire first averaging digit is zero.
After its removal the ordinary errors start at depth one.
This order is necessary: their initial lower bound
$\ell+(\ell-D)=0$ does not itself give trivial residue action.
At odd top that bound is already one.
All remaining Schur and change-of-basis errors are controlled by
\[
 m-2h>0,\qquad D+\delta-m=\delta>0,\qquad 2D-m=m>0.
\]
Thus the support argument, its characters, and its probability
measures extend with the lower principal congruence action trivial.

The lower triangular Schur factor has lower-left residue zero,
because $h>0$.  Its lower coefficient is now the finite
Green Bessel coefficient.  A nonzero coefficient at
$\diag(a,d)$ requires $a=d$:
left and right generic equivariance give the same nontrivial
character under every $n(x)$ only in that case.
Therefore its residue is scalar, exactly as required in the
even-top contraction.
All middle corrections have positive congruence depth on the
lower type, so this finite coefficient is independent of the
upper middle variable.
Lemmas~\ref{lem:upper-gl2-action}
and~\ref{lem:upper-joint-average} apply to that upper factor with
its refinement and residue operators.
The counts and characters in the two cited half-conductor
proofs are consequently unchanged.

The retained rank-two functional equation applies to the tame
supercuspidal $\Pi_\lambda$ with the projected Kirillov function
just computed.  The line
$\lambda(\zeta\circ N_{L/K})$ has positive Swan conductor $h$;
$\lambda$ is trivial on its principal-unit middle group.
Use the all-unit argument of
Corollary~\ref{prop:half-break-all-unit-mellin} with the finite
generic vector: the negative-depth cutoff follows from integrality
of the Schur pivot and the same weighted annulus cancellation.
In the norm sum take $e_L=v+T^h c_{\mathrm{aux}}$ and
$e_H=p_t+T^\delta v^\sigma+T^m c_{\mathrm{aux}}$.
The auxiliary terms do not change any principal-unit refinement.
The two stationary additive phases are both $\psi_L(c_{\mathrm{aux}})$,
so their product is one. In the rank-two period the low phase
instead cancels $\psi_K(\Tr_{L/K}c_{\mathrm{aux}})$ from the Bruhat
translation. This gives the same norm Gauss factor $\mathcal C_\zeta$.
The uniformizer conventions remain
\[
 \omega_{\pi_\Gamma}(T)=-\Gamma(T),\qquad
 \omega_{\Pi_\lambda}(T)=-\lambda(T),\qquad
 \omega_{\tau_\eta}(T)=-\eta(T).
\]
The calculation in the proof of Lemma~\ref{lem:absorbed-pair-conductor}
with \(e=1,\ r=h>h_0=0\) gives distance \(h\).
The minimal quadratic row of \S\ref{sec:normal} gives Swan conductor \(4(m+h)\).
This is also the Swan conductor of the two Mackey summands.
The determinants agree; the Euler factors and their duals
are one.  Unramified twisting and additive-character covariance
therefore restore all the asserted normalizations.
\end{proof}

\subsection{Interpolation across the midpoint}

\begin{lemma}[A rank-two Whittaker slice]
\label{lem:rank-two-gj-slice}
Let \(K\) have residue cardinality \(Q\), and let \(\psi_K\) have
conductor \(T\OO_K\). Let \(\lambda\) be a regular
quasi-character of the unramified quadratic extension \(L/K\),
of Swan conductor \(h_0\ge0\), and let \(\Pi_\lambda\) be its
canonical rank-two representation, with
\(\omega_{\Pi_\lambda}(T)=-\lambda(T)\).
Let \(\zeta\) be a quasi-character of \(K^\times\) of Swan
conductor \(h>h_0\), and let \(u\in\OO_K^\times\).
Suppose that a Whittaker function \(W\) of \(\Pi_\lambda\) satisfies
\begin{equation*}
W(n(x)g)=\psi_K(T^{-h_0}x/u)W(g),\qquad
 W(gu)=W(g)\quad(u\in \mathsf K_{h+1}^{(2)}).
\end{equation*}
Then
\begin{equation}
\begin{split}
&Q^{-(h+1)}
 \sum_{s_1,s_2\in\OO_K^\times/U_K^{h+1}}
 \zeta(s_1s_2)^{-1}\psi_K(T^{-h}(s_1+s_2))
 W\left(\begin{pmatrix}s_1&0\\T^{h-h_0}/u&s_2\end{pmatrix}^{-1}\right)\\
&\qquad =
 \omega_{\Pi_\lambda}(T)^{-h}\zeta(T)^{-2h}
 \eps_K(1/2,\Pi_\lambda\otimes(\zeta\circ\det),\psi_K)W(1).
\end{split}
\label{eq:rank-two-gj-slice}
\end{equation}
The canonical type vector has the required congruence invariance,
including when \(h_0=0\).
\end{lemma}
\begin{proof}
Put \(\Pi_\zeta=\Pi_\lambda\otimes(\zeta\circ\det)\) and
\(C_h=\mathsf K_{h+1}^{(2)}\). Its conductor has Swan part \(2h\), and
its Euler factors and their duals are one: the inducing
character \(\lambda(\zeta\circ N_{L/K})\) has Swan conductor
\(h\), and the rank-two type conductor is \(2(h+1)\).

Choose a \(C_h\)-fixed vector \(v\) giving
\(W_\zeta(g)=\zeta(\det g)W(g)\), and average its Whittaker
functional \(\mathcal A\) over \(C_h\). The functional
\(\mathcal A_{C_h}\) is a smooth contragredient vector. Its
matrix coefficient
\begin{equation*}
f(g)=\mathcal A_{C_h}(\Pi_\zeta(g)v)
\end{equation*}
equals \(W_\zeta(g)\) whenever \(g\) normalizes \(C_h\), in
particular on \(K^\times\GL_2(\OO_K)\).
It equals \(W(1)\) on \(C_h\).

We apply the Godement--Jacquet equation to
\(\phi=1_{I_2+T^{h+1}M_2(\OO_K)}\), using self-dual
additive measure and \(d^\times g=|\det g|_K^{-2}\,dX\).
Since \(\vol(\OO_K)=Q^{1/2}\), the volume
of this additive matrix coset is \(v_h=Q^{-4h-2}\), and
\begin{equation*}
\widehat\phi(Y)=v_h\psi_K(\tr Y)
                  1_{T^{-h}M_2(\OO_K)}(Y),\qquad
 Z(\phi,f,s)=v_hW(1).
\end{equation*}
For \(Y=T^{-h}B\) with \(B\) integral invertible over \(K\),
put \(r_B=v_K(\det B)\ge0\). The determinant factor of the
dual integral, with \(X_s=Q^{-(s-1/2)}\), is
\begin{equation*}
|\det Y|_K^{3/2-s}=Q^{2h-r_B}X_s^{2h-r_B}.
\end{equation*}
In its convergence chamber this is a Laurent expansion in
\(X_s^{-1}\), with highest power \(X_s^{2h}\).
Only \(B\in\GL_2(\OO_K)\) contributes to that
coefficient. On this set \(T^{-h}B\) normalizes \(C_h\), so
\begin{equation*}
f((T^{-h}B)^{-1})
 =\omega_{\Pi_\lambda}(T)^h\zeta(T)^{2h}
       \zeta(\det B)^{-1}W(B^{-1}).
\end{equation*}
Comparing this coefficient in the matrix-coefficient
functional equation, and using \(Q^{2h}v_h=Q^{-2(h+1)}\), gives
\begin{equation*}
\begin{aligned}
 &Q^{-2(h+1)}
 \sum_{B\in\GL_2(\OO_K/T^{h+1})}
  \zeta(\det B)^{-1}\psi_K(T^{-h}\tr B)W(B^{-1})\\
 &\qquad =
 \omega_{\Pi_\lambda}(T)^{-h}\zeta(T)^{-2h}
 \eps_K(1/2,\Pi_\zeta,\psi_K)W(1).
\end{aligned}
\end{equation*}
No assertion about the other determinant coefficients is needed.

Put \(c_{\mathrm{GJ}}=T^{h-h_0}/u\). If \(B_{21}=y\), the
summand changes under \(B\mapsto Bn(x)\) by
\(\psi_K(T^{-h}(y-c_{\mathrm{GJ}})x)\).
The multiplication pairing modulo \(T^{h+1}\) is perfect.
Averaging over \(x\) therefore restricts the sum to
\(B_{21}=c_{\mathrm{GJ}}\). Since \(c_{\mathrm{GJ}}\in T\OO_K\),
every such invertible matrix has a unique expression
\begin{equation*}
B=\begin{pmatrix}s_1&0\\c_{\mathrm{GJ}}&s_2\end{pmatrix}n(x),
 \qquad s_i\in(\OO_K/T^{h+1})^\times .
\end{equation*}
The summand is constant in \(x\), giving the factor \(Q^{h+1}\)
and proving \eqref{eq:rank-two-gj-slice}.
Finally the canonical vector is fixed by \(\mathsf K_{h_0+1}^{(2)}\):
the ordinary parameter has valuation \(-h_0\), and its middle
operators are trivial on this subgroup. At \(h_0=0\) the
finite cuspidal type is inflated from the residue group and is
trivial on \(\mathsf K_1^{(2)}\).
\end{proof}

\begin{lemma}[A common finite coefficient functional]
\label{lem:quartic-reference-functional}
We use the fields and characters of
Definition~\ref{def:quartic-strict-gap-data}, with \(\lambda\)
regular, with \(\bar c\notin k_2\) if \(h_0>0\), and with
regular tame restriction if \(h_0=0\).
Write \(m=2\ell-1+\kappa\), \(b=\ell+\kappa\), and assume
\(0\le h_0<\ell\le h<m\).
Normalize \(\xi(T)=\lambda(T)=\zeta(T)=1\), put
\(d_{\mathrm{rel}}=D-\delta=h-h_0\) and
\(u_H=p_t+T^\delta v^\sigma\), and set
\(A_\ell=\OO_K^\times/U_K^\ell\).
There is a linear functional \(\mathcal L_{\mathrm{int}}\)
on the functions on \(A_\ell^2\) such that, for every pair
of characters \(\vartheta_i\) of \(A_\ell\), extended by
\(\vartheta_i(T)=1\),
\begin{equation}
\begin{split}
\mathcal L_{\mathrm{int}}(\vartheta_1\otimes\vartheta_2)
={}&\eps_K(1/2,\zeta_H,\psi_K)^2
 \vartheta_1(u_H)^{-1}\vartheta_2(u_H)^{-1}\\
&\quad{}\times
 \prod_{i=1}^2\eps_K(1/2,\zeta\vartheta_i,\psi_K).
\end{split}
\label{eq:quartic-interpolation-25}
\end{equation}
For the canonical \(W_K\) of \(\Pi_\lambda\), normalized by
\(W_K(1)=1\) and with character
\(x\mapsto\psi_K(T^{-h_0}x/p_t)\), the function
\begin{equation}
 f_\lambda(x_1,x_2)=
 W_K\bigl(u_-(T^{d_{\mathrm{rel}}}x_2)
                      \diag(x_1,x_2)\bigr)
\label{eq:quartic-interpolation-17}
\end{equation}
descends to \(A_\ell^2\), and
\begin{equation*}
\eps_F(1/2,\pi_\Gamma\times\tau_\eta,\psi_F)
       =(-1)^\delta\mathcal L_{\mathrm{int}}(f_\lambda).
\end{equation*}
This includes \(m=2\ell,h=\ell,h_0=0\), with the quadratic test and its middle refinement.
\end{lemma}
\begin{proof}
By the grade calculation in the proof of
Lemma~\ref{lem:absorbed-pair-conductor}, with \(e=1,\ r=h>h_0\),
the distance is \(h\), also when \(h=\ell\).
The minimal quadratic approximation \(T^{-m}t\) has level \(m\).
Thus \S\ref{sec:normal} gives pair Swan conductor
\(8(m+h)/2=4(m+h)\). The same conductor for the parabolic
references follows from the rank-two pair formula and
multiplicativity. The functional equation therefore selects
the integrated determinant annulus
\(v_F(\det g)=-4\delta\). This selects a coefficient; it does
not evaluate it.

\proofstep{1}{The section and its projection}\hypertarget{proofstep:1390947}{} 
In the integral inner basis \((1,t)\), write \(M_x^{(t)}\) for multiplication
by \(x\in K\), and put
\begin{equation*}
p_t=t+t^\sigma,\qquad e_1=(1,0)^{\mathsf t},\qquad
 \mathbf p=(0,1),\qquad C_\xi=T^{-m}M_t^{(t)} .
\end{equation*}
Thus, as \(F\)-linear maps on \(K\),
\begin{equation}
e_1\mathbf p=(1+\sigma)/p_t,\qquad
 \mathbf p M_x^{(t)}e_1=\Tr_{K/F}(x)/p_t .
 \label{eq:quartic-interpolation-2}
\end{equation}
On the upper off-diagonal block use the original generic character
\begin{equation}
\chi_P(n_+(S))
   =\psi_F(T^{-h_0}\mathbf p S e_1),\qquad
 n_+(S)=\begin{pmatrix}I&S\\0&I\end{pmatrix}.
 \label{eq:quartic-interpolation-3}
\end{equation}
The two inner diagonal blocks have generic character \(\psi_m\).
The lower representation \(\Pi_\lambda\) has Whittaker character
\(x\mapsto\psi_K(T^{-h_0}x/p_t)\), and its chosen Whittaker function
\(W_K\) satisfies \(W_K(1)=1\).

The common projection, written in the integral coordinates, is
\begin{equation}
\mathcal P
  =q^{-4D}\!
   \sum_{R\in T^{\ell-D}M_2(\OO_F)/T^\ell M_2(\OO_F)}
       \chi_P(n_+(R))^{-1}\,[n_+(R)].
 \label{eq:quartic-interpolation-4}
\end{equation}
Representatives in \eqref{eq:quartic-interpolation-4} are fixed once for both representations. The
denominator acts on each initial vector by \eqref{eq:quartic-interpolation-3}, so the summand is
independent of its representative. Both vectors are averaged over this quotient. An additional stabilizer of the type vector may repeat
terms; its probability average is unchanged. The reference vector need
not have that additional stabilizer.
The brackets denote the corresponding right-translation operator.

Initially take \(\tau_i=\tau_{\xi\vartheta_i}\), with canonical
vectors \(v_i\) and Whittaker functionals \(\ell_i\) normalized by
\(\ell_i(v_i)=1\). Although the statement uses
\(\vartheta_i(T)=1\), their values on \(T\) will be varied
independently in the boundary argument. The fixed characters \(\mu_i\) below are trivial here; the midpoint lemma uses the identical inducing section with nontrivial fixed \(\mu_i\).

Let \(P^-\) be the lower block parabolic. In its open chart
define the inducing section by
\begin{equation}
f_0(n_+(S))
    =\mathbf1_{T^\ell M_2(\OO_F)}(S)\,
       \chi_P(n_+(S))\,v_1\otimes v_2,
 \label{eq:quartic-interpolation-5}
\end{equation}
and extend by the normalized \(P^-\)-equivariance law, setting it to
zero off this chart. This is a smooth section: its support modulo
\(P^-\) is a compact open subset of the chart. Put
\begin{equation}
V_\ell=\vol(T^\ell M_2(\OO_F)),\qquad
 W_{f_0}(g)=V_\ell^{-1}
    \int_{M_2(F)}
       (\ell_1\otimes\ell_2)
       f_0(n_+(S)g)\,\chi_P(n_+(S))^{-1}\,dS .
 \label{eq:quartic-interpolation-6}
\end{equation}
We may use \(0<|z_2/z_1|<q^{-4}\) throughout the reference
calculation, choosing generic inducing characters. In fact the
integral converges absolutely there on every translate of \(f_0\).
On its support write
\[
 n_+(S)g=\begin{pmatrix}P&0\\ C&Q\end{pmatrix}n_+(S').
\]
For \(g\) in a compact set, \(Q\) is bounded by the bottom row
of blocks and the bound on \(S'\). Also
\(P^{-1}=(I,S')g^{-1}\begin{pmatrix}I\\0\end{pmatrix}\) is bounded. On the two
quadratic supports write \(v_F(\det Q)=2\nu\),
\(v_F(\det g)=2u\), with \(\nu\) bounded below and \(u\)
bounded. Then \(v_F(\det P)=2(u-\nu)\). The adjugate of
\(P^{-1}\) shows that the entries of \(P\), hence also of
\(S=(P,PS')g^{-1}\begin{pmatrix}0\\I\end{pmatrix}\), have valuations at least
\(-2\nu-O(1)\). The volume is \(O(q^{8\nu})\), while the
normalized modulus is \(q^{2u-4\nu}\). After extracting the
central powers the two quadratic Whittaker functions are bounded
on their support modulo upper unipotents and the centre. Thus the
absolute integral on this cell is
\[
 O\bigl(q^{4\nu}|z_1|^u|z_2/z_1|^\nu\bigr).
\]
The same bound holds with the fixed unitary characters of the
midpoint calculation.

Upper-block translations and the two inner upper unipotents
now give the prescribed left character by changes of variables.
This defines a Whittaker functional on the span of the translates.
It extends to the induction by the compact averaging argument
of Lemma~\ref{lem:even-repeated-comparison}. Only the normalized
unit coefficients will be needed after cancelling the central
powers. At \(g=1\)
its integrand is the characteristic function of the ball in \eqref{eq:quartic-interpolation-5};
therefore \(W_{f_0}(1)=1\) exactly.

Right translation of \eqref{eq:quartic-interpolation-5} by this upper ball has character \eqref{eq:quartic-interpolation-3}.
Consequently \eqref{eq:quartic-interpolation-4} is defined on \(f_0\), and left genericity gives
\((\mathcal P W_{f_0})(1)=1\). The initial vector has the upper-ball character \eqref{eq:quartic-interpolation-3}, so its projected Whittaker value at the identity is also one.

We specify the coordinates in which to use these vectors.
Take the compact model directly in split coordinates with inner
basis $(1,t)$ and outer basis $(1,c(p_t+T^Dc))$, choosing an
auxiliary regular residue $c$ at $h_0=0$. In particular the
lower-left residue of the lower ordinary coefficient when
$h_0>0$ is $1/\bar p_t$. Use the generic line for
\eqref{eq:quartic-interpolation-3} and the two inner characters
$\psi_m$. Indeed in $N_4\cap J_4$ the two inner upper roots
are trivial modulo $T^\ell$ by the multiplier condition.
The remaining upper block modulo $T^\ell$ is a $K$-root in
$J_\lambda$, with the prescribed lower generic character.
At even top the upper semilinear root of depth $\ell$ acts on
the upper-fixed line for $h_0<\ell$ and on the translated line
computed below for $h_0=\ell$. These are the type laws of
Lemma~\ref{lem:integral-unramified-companion-vector} in the split
realization. Using a conjugate realization of the type requires
transporting the vector and functional together.

First stretch by $\Delta=\diag(I,T^DI)$. In other words evaluate
each projected Whittaker function on $\Delta g\Delta^{-1}$.
The left character is now the standard one for $\psi_m$.
On the right the upper ball of depth $\ell$ has the required
character by \eqref{eq:quartic-interpolation-4}.
A lower-left root of depth $b$ becomes a root of depth $b+D$.
Commutation through a shear of depth $\ell-D$ gives diagonal
errors at depth $b+\ell=m+1$ and a twice-upper term at
$2\ell+b-D>h_0$ and at least $\ell$. The lower root itself
acts trivially, also on the section: in its upper ball both
pivots change only at depth $\ell+b+D$ and the ball and its
character are preserved. A diagonal increment of depth $b$
changes the averaging parameter only at depth $b+\ell-D=h_0+1$.
Reindex the entire average by the two diagonal units. The
diagonal ordinary traces on the initial vectors use $C_\xi$,
since all lower characters are trivial at depth $b$.
The inner upper roots at depth $\ell$ also preserve the average:
left or right multiplication of $R$ by such a root preserves
$\mathbf p R e_1$ exactly. On the section the ball is preserved
and the same identity preserves its modulation. Thus before
the final shear the right ordinary matrix, up to the factor
$T^{-m}$, can be taken to be
\[
 A_0=\begin{pmatrix}M_t^{(t)}&0\\e_1\mathbf p&M_t^{(t)}\end{pmatrix}.
\]
The root calculations suffice by block Gaussian decomposition,
as $2b>m$.

The quadratic test uses $X=t+T^\delta v$ in its own basis
$(1,X)$. Write $M_X$ in this basis, $e_2=(0,1)^{\mathsf t}$,
and set
\[
 y=(M_X-M_t^{(t)})e_2,\qquad
 U=(y,M_X y)=T^\delta V_\delta .
\]
Here $T^{-\delta}y$ has nonzero residue: its entries reduce
to the traces of $\bar t^\sigma\bar v$ and $\bar v$, which
cannot both vanish. Irreducibility of the residual polynomial
gives $V_\delta\in\GL_2(\OO_F)$. Use, for both functions, the
full argument
\[
 \Delta n_+(U)\,g\, n_+(U)^{-1}\Delta^{-1}.
\]
Conjugation by $n_+(U)$ preserves the standard generic
character and the congruence groups. The ordinary matrix is
now $n_+(U)^{-1}A_0 n_+(U)$. Its upper-left block is
$M_t^{(t)}+y\mathbf p=M_X$, and the upper-right block kills
$e_1$ because $M_X y=Ue_2$. This proves both the exact
opposite trace law on the test block and the triviality on
the lower roots $e_1 y'$ used to restrict the dual column.
The shear is kept inside the argument throughout. It need
not stabilize the projected vector.

We can now apply the first paragraph of the proof of
Proposition~\ref{prop:strict-gap-rs-reduction}. In the original
companion coordinates, right
upper roots at depth \(\ell\) force
\(\mathbf r_2g\equiv\mathbf r_2\pmod{T^b}\), where
\(\mathbf r_2=(0,1)\). Lemma~\ref{rev-unr-determinant} then gives
\(g\in N_2\mathsf K_\ell\). For \(m=2\ell\), the remaining
digit \(1+T^\ell Y\) has zero bottom increment modulo \(T\).
Commuting it with the quadratic right generic root
\(1+T^\ell x E_{12}\) and using left genericity forces
\(\Psi(xY_{11})=1\) for every \(x\in k\), since the companion
subdiagonal is one. Thus \(Y_{11}=0\), and the upper digit
disappears in the left quotient. In both parities
\(g\in N_2\mathsf K_b\), where the opposite ordinary characters cancel. The original integral
is consequently exactly
\begin{equation}
C_0=\vol((N_2\cap \mathsf K_b)\backslash \mathsf K_b).
 \label{eq:quartic-interpolation-6a}
\end{equation}
Only the right laws just checked and the quadratic support enter this
argument; the integral-translate hypothesis used later in that
proposition is not needed for \eqref{eq:quartic-interpolation-6a}. In particular \eqref{eq:quartic-interpolation-6a} is independent
of \(z_i=\vartheta_i(T)\), since the argument has been confined to
unit determinant and the compact type.

The quadratic test, its whole middle representation, the upper-root
weights, and all quotient measures are identical in the two dual
integrals. The common section is \eqref{eq:quartic-interpolation-5}, and both averages run over the quotient in \eqref{eq:quartic-interpolation-4}.

\proofstep{2}{The exact matrix and the Jacquet integral}\hypertarget{proofstep:1396914}{} 
In the determinant annulus selected by the local conductor formula,
the companion transition and its central extraction give, with
\(j=d_{\mathrm{rel}}\),
\begin{equation}
G=\begin{pmatrix}V_\delta^{-1}&0\\T^jA&AV_\delta\end{pmatrix},
       \qquad V_\delta,A\in\GL_2(\OO_F).
 \label{eq:quartic-interpolation-7}
\end{equation}
For a term \(R\) of \eqref{eq:quartic-interpolation-4}, put \(V_{\delta,R}=V_\delta+T^jR\). Then
\begin{equation}
G n_+(R)=
 n_+\!\left(V_\delta^{-1}R V_{\delta,R}^{-1}A^{-1}\right)
 \begin{pmatrix}V_{\delta,R}^{-1}&0\\T^jA&AV_{\delta,R}\end{pmatrix}
 \label{eq:quartic-interpolation-8}
\end{equation}
whenever \(V_{\delta,R}\) is invertible over \(F\).
It is always integral. It is necessarily a unit matrix unless
\(m=2\ell\) and \(h=\ell\).

Multiplication verifies \eqref{eq:quartic-interpolation-8}, without a truncated inverse.
The minimum valuation of \(T^jR\) is
\begin{equation}
d_{\mathrm{rel}}+\ell-D=h+\ell-m.
 \label{eq:quartic-interpolation-9}
\end{equation}
This is at least one at odd top, and at even top if \(h>\ell\).
It is zero at even top with \(h=\ell\), explaining precisely the
additional possibility. The chart \eqref{eq:quartic-interpolation-7} follows by
using the transition $\Delta n_+(T^\delta V_\delta)$ of Step~1
and performing upper block elimination after multiplying by
the central \(T^\delta\). In the integral coordinates, for the
representative \(g=T^{-2\delta}A\) on the test support, the
matrix before this elimination is
\[
 \begin{pmatrix}
 V_\delta A&T^{-j}(I+V_\delta A V_\delta)\\
 T^j A&A V_\delta
 \end{pmatrix}.
\]
Left multiplication by \(n_+(T^{-j}(V_\delta^{-1}A^{-1}+V_\delta))\)
gives \eqref{eq:quartic-interpolation-7}. Its generic value
is the same in the two integrals. In particular that formula is valid also for
\(D\ge\ell\).

Suppose \(V_{\delta,R}\in\GL_2(\OO_F)\). After the common left
inner upper corrections write the remaining matrix as
\begin{equation}
H=u_-(L_0)\diag(k_1,k_2),\qquad
 L_0=T^{d_{\mathrm{rel}}} k_2n_1^{-1},\qquad
 k_1=n_1V_{\delta,R}^{-1},\quad k_2=n_2AV_{\delta,R} .
 \label{eq:quartic-interpolation-10}
\end{equation}
We may restrict to corrections with $k_i$ in
$\OO_K^\times \mathsf K_\ell^{(2)}$. Indeed before correction
the two diagonal pivots $U_1,U_2$ are integral units. For the
Jacquet integral below the extra pivots are ordinary, so the
claim follows from quadratic support. For compact support an
upper correction taking the integral matrix into the type is
integral. Its corrected lower-right block $n_2U_2$ is a
multiplier modulo $T^\ell$. Subtract the corrected upper-right
block times $(n_2U_2)^{-1}$ times the corrected lower-left
block from the corrected upper-left block. This shows that
$n_1U_1$ is also a multiplier to that precision. The corrections
are unique modulo depth $\ell$ since an inner upper unipotent
multiplier is the identity.
If \(h_0<\ell\), the normalized coefficient \eqref{eq:quartic-interpolation-6} at \eqref{eq:quartic-interpolation-10} is
\begin{equation}
W_{\xi\vartheta_1}(k_1)\,
 W_{\xi\vartheta_2}(k_2)\,
       \mathbf1_{\{(L_0)_{\mathrm{sl}}\in T^b\OO_K\}},
 \label{eq:quartic-interpolation-11}
\end{equation}
where \(L_0=M_{(L_0)_{\mathrm{lin}}}^{(t)}
              +M_{(L_0)_{\mathrm{sl}}}^{(t)}\sigma\).

The exact Gaussian factorization is
\begin{equation*}
n_+(S)H=
 \begin{pmatrix}
  (I+SL_0)k_1&0\\
  L_0k_1&(I+L_0S)^{-1}k_2
 \end{pmatrix}
 n_+(S'),\qquad
 S'=k_1^{-1}(I+SL_0)^{-1}Sk_2 .
 \end{equation*}
The condition \(S'\in T^\ell M_2(\OO_F)\) is equivalent to
\(S\in T^\ell M_2(\OO_F)\). For the converse put
\(S_0=k_1S'k_2^{-1}\); the inverse is
\(S=S_0(I-L_0S_0)^{-1}\). All inverses here are integral because
\(L_0\in T M_2(\OO_F)\). Thus the integration domain is exactly
the original ball and neither pivot has a parabolic modulus factor.

The two extra Levi pivots have depth at least \(\ell+d_{\mathrm{rel}}\ge b\).
Their ordinary characters multiply to
\begin{equation}
\psi_F\bigl(\tr(C_\xi[S,L_0])\bigr).
 \label{eq:quartic-interpolation-13}
\end{equation}
To check that this expression is exact, write
\(k_i=M_{x_i}^{(t)}(1+T^\ell Y_i)\). Moving an ordinary pivot through
\(k_i\) changes its coefficient by depth at least \(\ell-m\);
its contribution therefore has depth at least \(2\ell+d_{\mathrm{rel}}-m>0\).
Quadratic pivot errors have depth at least \(2\ell+2d_{\mathrm{rel}}-m>0\).
The \(\vartheta_i\) are trivial on
these pivots. These estimates retain all ordinary scalars of \(k_i\)
themselves.

For \(h_0<\ell\), \eqref{eq:quartic-interpolation-3} is trivial on the ball and also on its image
under the two unit \(k_i\). Therefore the only \(S\)-dependence is
\eqref{eq:quartic-interpolation-13}. Orthogonality of the trace pairing gives
\begin{equation}
[M_t^{(t)},L_0]\in T^bM_2(\OO_F).
 \label{eq:quartic-interpolation-14}
\end{equation}
Commutation with \(M_t^{(t)}\) multiplies the semilinear coefficient by the
unit \(p_t\), so this is the condition in \eqref{eq:quartic-interpolation-11}. On that condition
the integral is \(V_\ell\); division by \(V_\ell\) gives one, with no
sign. Otherwise it is zero. If one diagonal quadratic coefficient
vanishes, \eqref{eq:quartic-interpolation-11} remains zero; no division by such a coefficient has
been made.

\proofstep{3}{Compact coefficient in field-unit coordinates}\hypertarget{proofstep:1401335}{} 
Assume \(h_0<\ell\). For \eqref{eq:quartic-interpolation-10}, let \(x_i\in\OO_K^\times\)
be its two exact field-unit parts, so
\(k_i=M_{x_i}^{(t)}(1+T^\ell Y_i)\). Let \(B_\xi(k_i)\) denote the
corresponding normalized quadratic coefficient for \(\xi\).
The coefficient, after removing the same left generic factors,
is
\begin{equation}
B_\xi(k_1)B_\xi(k_2)\,
 \mathbf1_{\{(L_0)_{\mathrm{sl}}\in T^b\OO_K\}}\,
 W_K\!\left(u_-((L_0)_{\mathrm{lin}})
                     \diag(x_1,x_2)\right).
 \label{eq:quartic-interpolation-15}
\end{equation}
This includes the tame lower representation when \(h_0=0\).

Modulo \(T^\ell\), the integral compact group is
\(K\)-linear in the two-by-two block coordinates. Suppose an upper
correction with inner diagonal blocks \(n'_1,n'_2\) and upper block
\(S'\) carries \eqref{eq:quartic-interpolation-10} into this compact group. Its bottom-right block is
\(n'_2k_2\). Since \(k_2\) is integral invertible, this first proves
that \(n'_2\) is integral. Modulo \(T^\ell\), it is a field
multiplier and an inner upper unipotent, hence it is the identity.
The bottom-left block now forces \(L_0\) to be \(K\)-linear modulo
\(T^\ell\). The upper-right block equation forces
\(S'=M_y^{(t)}\bmod T^\ell\), with \(S'\) integral. Subtracting its product
with the lower block from the upper-left block gives
\(n'_1=I\bmod T^\ell\).

Remove these positive inner upper corrections by the prescribed
generic laws. The remaining field-linear factorization is exactly a
factorization in \(N_KJ_\lambda\). Conversely, a factorization in
\(N_KJ_\lambda\) lifts by the indicated field upper root and the
ordinary and middle upper corrections. Thus the remaining
coefficient is the lower Whittaker coefficient, including any of its
zeros; compact support is not inferred from its conductor.

At odd top, the semilinear remainder beginning at \(T^\ell=T^b\)
acts by the ordinary trace. Its trace against the field-linear
coefficient is zero, so its value is one.
At even top, use the exact finite action
\(\mathcal H=H_1\otimes H_2\otimes H_{12}\) of
Lemma~\ref{lem:upper-gl2-action} . The original generic line on \(H_{12}\) is the unit
upper-fixed vector \(f\), because \(h_0<\ell\).
A lower semilinear middle displacement has coefficient
\begin{equation*}
f^*\mathsf D(zE_{21})f=\mathbf1_{\{z=0\}}.
 \end{equation*}
This forces the last semilinear digit to vanish, giving the cutoff
\(b=\ell+1\), and the nonzero coefficient is exactly one.

The entire normalized lower field action has also been accounted for.
Its possible upper residue correction acts as the identity on the
upper-fixed space by the cited lemma. This is particularly necessary
when \(h_0=0\): the lower residue representation is then the cuspidal representation of \(\GL_2(k_2)\). A diagonal residue acts by the two canonical diagonal
implementations and an off-diagonal coordinate permutation fixing
\(f\). The lower coefficient in \eqref{eq:quartic-interpolation-15} therefore remains intact.

On the two diagonal planes, factor a middle increment into its exact
field multiplier and its normalized semilinear displacement. Since
the lower character is trivial at depth \(\ell\), the resulting
ordinary character and radical refinement are precisely those of
\(\xi\). In particular the scalar is the complete expression
\(R_\xi(\tr Y)\Psi_K(t\det Y)\) in the canonical quadratic model. Mixed
ordinary terms have zero trace when one factor is semilinear and
the other field-linear; the two diagonal planes are orthogonal to
the lower off-diagonal plane. Thus their product is exactly
\(B_\xi(k_1)B_\xi(k_2)\).

Here the upper factor of \eqref{eq:quartic-interpolation-8}
was removed with its exact generic character before the integral
calculation. No change of lattice through that possibly
nonintegral factor is required in the split model of Step~1.

\proofstep{4}{The finite unit function}\hypertarget{proofstep:1405675}{} 
In the inner basis \eqref{eq:quartic-interpolation-2}, write \(n_1=I+sE_{12}\).
The field-linear addition to
\(L_0=T^{d_{\mathrm{rel}}} k_2n_1^{-1}\) equals its semilinear addition, because
\(E_{12}=(1+\sigma)/p_t\). The nonfield part of \(k_2\) contributes
only at depth \(d_{\mathrm{rel}}+\ell\ge b\). Therefore on the filter \eqref{eq:quartic-interpolation-14},
\begin{equation}
(L_0)_{\mathrm{lin}}\equiv T^{d_{\mathrm{rel}}} x_2\pmod{T^b}.
 \label{eq:quartic-interpolation-18}
\end{equation}
As \(b>h_0\), the lower coefficient in \eqref{eq:quartic-interpolation-15} is exactly \eqref{eq:quartic-interpolation-17}.
The same observation shows that \(f_\lambda\) is invariant under \(U_K^\ell\)
in either coordinate: its ordinary diagonal character is trivial
there, and the mixed lower change has depth \(d_{\mathrm{rel}}+\ell>h_0\).

The quadratic coefficient changes under \(\xi\mapsto\xi\vartheta_i\)
by exactly \(\vartheta_i(x_i)\), because \(\vartheta_i\) is trivial on
\(U_K^\ell\). This leaves the generic vector, every semilinear
middle operator, and its complete central refinement unchanged.
Consequently \eqref{eq:quartic-interpolation-11} and \eqref{eq:quartic-interpolation-15} differ only by replacing \(f_\lambda\) with
\(\vartheta_1\otimes\vartheta_2\).

All left generic characters, the weights in \eqref{eq:quartic-interpolation-4}, the quotient
volumes, and the whole quadratic test are placed in
\(\mathcal L_{\mathrm{int}}\). Both sides keep zero diagonal coefficients as
zeros. If there is no pair of diagonal compact reductions in
\eqref{eq:quartic-interpolation-10}, the support argument in the support calculation giving \eqref{eq:quartic-interpolation-15} and the Jacquet support
in the Jacquet calculation \eqref{eq:quartic-interpolation-11} both give zero. The remaining field-unit variables
are taken modulo \(U_K^\ell\), so this is a finite functional.

\proofstep{5}{Compact support at the even boundary}\hypertarget{proofstep:1407596}{} 
For every term \(R\) of \eqref{eq:quartic-interpolation-4}, a nonzero Whittaker
coefficient at \(Gn_+(R)\) requires
\(V_{\delta,R}\in\GL_2(\OO_F)\). The assertion remains valid
for a regular tame lower character.

Suppose \(Gn_+(R)=nJ\) with \(n\) upper unipotent and
\(J\) in the extended compact group. The determinant is a
unit. The field part of \(J\) therefore has valuation zero, and
\(J\) is integral invertible. Its residue is \(K\)-linear in block
coordinates. This remains true for the tame group, whose residue is
the whole \(\GL_2(k_2)\).

The bottom-left block gives
\begin{equation*}
T^jA=n_{22}J_{21}.
 \end{equation*}
The last row of \(J_{21}\) is consequently zero modulo \(T\), since
the last row of the upper unipotent \(n_{22}\) is \((0,1)\).
A nonzero multiplication matrix of \(k_2\) is invertible, so it
cannot have a zero last row. Hence \(J_{21}=0\bmod T\).
Invertibility of \(J\) now forces \(J_{22}\) to be an invertible
field multiplier modulo \(T\). The bottom-right block is
\begin{equation*}
AV_{\delta,R}=n_{22}J_{22}.
 \end{equation*}
Its determinant is a unit, since \(\det n_{22}=1\). Thus \(V_{\delta,R}\)
is a unit. The determinant calculation proves integrality of \(n_{22}\); it is not an input to the argument.

At \(m=2\ell\), \(h=\ell\), allow independent values
\(z_i=\vartheta_i(T)\) with fixed restrictions of \(\vartheta_i\)
to \(\OO_K^\times\). After the common central factor
\((z_1z_2)^{-\delta}\) is removed, the reference dual coefficient
is represented in a nonempty convergence chamber by
\begin{equation}
\sum_{\nu\ge0}\mathfrak c_\nu(z_2/z_1)^\nu .
 \label{eq:quartic-interpolation-21}
\end{equation}
Its coefficient \(\mathfrak c_0\) is exactly the unit-pivot functional of
the unit-matrix comparison \eqref{eq:quartic-interpolation-18}. Every coefficient \(\mathfrak c_\nu\), \(\nu>0\), is zero.
Thus that unit-pivot functional gives the entire reference factor.

Do not use the inverse \(V_{\delta,R}^{-1}\) when it is not a
unit. In the original integral, let \(S'\in T^\ell M_2(\OO_F)\)
be the upper chart coordinate of the section \eqref{eq:quartic-interpolation-5}. Comparing the
blocks in
\(n_+(S)Gn_+(R)\in P^-n_+(S')\) gives the exact Levi pivots
\begin{equation}
B^{-1},\quad AB,\qquad B=V_{\delta,R}-T^jS',
 \qquad
 S=(B^{-1}-V_\delta^{-1})T^{-d_{\mathrm{rel}}}A^{-1}.
 \label{eq:quartic-interpolation-22}
\end{equation}
For example the second pivot is \(A(V_{\delta,R}-T^jS')\); multiplying
the first pivot by \(V_{\delta,R}-T^jS'\) gives the identity. This proves
\eqref{eq:quartic-interpolation-22} without a Schur-complement approximation.

The matrix \(B\) is integral. On a nonzero quadratic Whittaker
coefficient each pivot has scalar valuation, because the canonical
quadratic support is \(N_2K^\times \mathsf K_\ell^{(2)}\). The determinant
valuations are therefore \(-2\nu,2\nu\), with \(\nu\) a
nonnegative integer. Since \(B\equiv V_{\delta,R}\pmod T\),
we have \(\nu=0\) if and only if \(V_{\delta,R}\in\GL_2(\OO_F)\).
The singular set \(\det B=0\) has measure zero and is outside the
open parabolic chart; it does not contribute.

Changing \(z_i\) leaves the section on its compact chart, its
identity normalization, all finite operators, and \eqref{eq:quartic-interpolation-4} unchanged.
At a pivot of scalar valuation \(a\), the corresponding quadratic
central character contributes \(z_i^a\). Thus the \(\nu\)-cell
contributes exactly \(z_1^{-\nu}z_2^\nu\); its remaining coefficient
is independent of \(z_i\). The scalar extraction preceding \eqref{eq:quartic-interpolation-7}
contributes \((z_1z_2)^{-\delta}\). This proves the asserted
dependence in \eqref{eq:quartic-interpolation-21}.

The estimate in Step~1 applies with \(u=0\) and \(Q=AB\).
Indeed the column in the dual chart is confined to
\((T^\ell\OO_F)^2\) by the lower roots checked in Step~1, as
in Proposition~\ref{prop:strict-gap-rs-reduction}. On each
determinant annulus the quadratic test has compact support modulo
\(N_2\), and the projector is finite. Hence the estimate is
uniform on representatives for the selected annulus and gives
\(|\mathfrak c_\nu|=O(q^{4\nu})\). We can integrate the series
termwise there. To select the annulus, first expand the dual
integral for fixed generic \(z_i\) in the half-plane of absolute
convergence in the spectral variable. Its Laurent coefficients
are the integrated annuli. The original integral is \(C_0\)
and the factor is a monomial, so uniqueness selects the indicated
coefficient before we compare powers of \(z_2/z_1\).

The reference factor is evaluated independently by multiplicativity
and Proposition~\ref{prop:common-quadratic-pair} for the two inducing characters over \(K\). For each inducing
branch the two \(K\)-characters have Swan conductors \(m\) and \(h\).
At \(\psi_F\), changing its unramified label by \(z_i\) multiplies
the product by \(z_i^{m+h}\), as is seen directly from the two
normalized Tate sums. Changing the additive character to
\(\psi_m\) multiplies it by \(z_i^{-2m}\), from the determinant
of the four-dimensional pair. The net factor is therefore
\(z_i^{h-m}=z_i^{-\delta}\).
After the common central extraction, the exact reference factor
is independent of \(z_1,z_2\).

Uniqueness of a convergent power series on the above disk now gives
\(\mathfrak c_\nu=0\) for every \(\nu>0\), and \(\mathfrak c_0\) equals the whole
normalized factor. This conclusion holds for each fixed pair of
unit characters. More strongly, each \(\nu\)-cell coefficient is a
linear functional on their finite unit-character values, by the
same compact quadratic coefficient law used in the unit-matrix comparison \eqref{eq:quartic-interpolation-18}.
Finite Fourier inversion therefore shows that the sum of all
positive-\(\nu\) cells is the zero functional before substitution
of a lower Whittaker coefficient. Finally meromorphic continuation
extends the identity in the unramified labels; at exceptional
parameters this means analytic specialization of the specified
Jacquet coefficient, with no claim about a Whittaker functional on a
nongeneric irreducible constituent.

Outside the even boundary every projected \(V_{\delta,R}\) is a unit
by \eqref{eq:quartic-interpolation-9}. At the boundary the support has only unit
terms, and the valuation-series argument shows that their
reference value is the whole reference factor. Thus the same
finite functional works in all the stated cases.
Proposition~\ref{prop:common-quadratic-pair} and multiplicativity evaluate its character transform:
each high branch has Swan \(m\), and \(\vartheta_i\) has
Swan at most \(\ell-1\), so its exact Tate ratio is
\(\vartheta_i(u_H)^{-1}\); each low branch is
\(\zeta\vartheta_i\), still of Swan \(h\).
This proves \eqref{eq:quartic-interpolation-25}.
The central extraction has the additional sign
\((-1)^\delta\), since
\(\omega_{\pi_\Gamma}(T)=-\Gamma(T)\), whereas the two
quadratic inducing central signs have product \(+1\).
Every other central value in the normalization is one.
This proves the second identity of the lemma. The test has
been retained as a whole coefficient in the functional;
no conjugate-refinement assumption was made at \(h=\ell\).
\end{proof}

\subsubsection{The midpoint coefficient}

\begin{lemma}[The modulated midpoint coefficient]
\label{lem:quartic-midpoint-functional}
We use Definition~\ref{def:quartic-strict-gap-data}, assume
\(m=2\ell\), \(h_0=\ell<h<m\), and
\(\bar c\notin k_2\). Normalize
\(\xi(T)=\lambda(T)=\zeta(T)=1\), and put
\(\mu_1=1,\mu_2=\lambda|_{K^\times}\),
\(n_c=N_{k_4/k_2}(\bar c)\).
The normalized parabolic comparisons with
\(\tau_{\xi\mu_1\vartheta_1}\boxplus
 \tau_{\xi\mu_2\vartheta_2}\)
give the same finite coefficient functional as the quartic vector when the two variable characters are replaced by
\begin{equation*}
f_{\lambda,\mathrm{mid}}(x_1,x_2)
 =\Psi_K\bigl((n_c/\bar p_t)(1+a/a^\sigma)\bigr)
   \frac{W_K(u_-(T^{h-h_0}x_2)\diag(x_1,x_2))}
        {\mu_1(x_1)\mu_2(x_2)}
 \quad(\bar x_1=\bar x_2=a),
\end{equation*}
extended by zero on unequal residues.
This is a function on \(A_\ell^2\). Its evaluation is
\begin{equation*}
\begin{split}
&\eps_F(1/2,\pi_\Gamma\times\tau_\eta,\psi_F)\\
&\quad=\Psi_K(n_c/\bar p_t)\,
 \eps_K(1/2,\zeta_H,\psi_K)
 \eps_K(1/2,\zeta_H\lambda|_{K^\times},\psi_K)
 \eps_K(1/2,\Pi_\lambda\otimes(\zeta\circ\det),\psi_K).
\end{split}
\end{equation*}
\end{lemma}
\begin{proof}
We use the same integral coordinates, exact matrix chart, section,
and probability projector as in the proof of
Lemma~\ref{lem:quartic-reference-functional}.
Here \(D=\ell\) and \(d_{\mathrm{rel}}=h-\ell>0\), so
every projected \(V_{\delta,R}\) is a unit. The extra pivots have
depth at least \(\ell+d_{\mathrm{rel}}>\ell\), where
\(\mu_2=\lambda|_{K^\times}\) is trivial.
The ordinary support and original volume calculations are unchanged.

\proofstep{1}{The original generic vector}\hypertarget{proofstep:1416966}{} 
Assume \(m=2\ell\), \(h_0=\ell<h<m\). Let \(\bar c\in k_4\setminus k_2\)
be the leading lower coefficient, put \(n_c=N_{k_4/k_2}(\bar c)\),
and use the lower basis
\((1,c(p_t+T^\ell c))\). The residue of multiplication by \(c\)
in this basis is
\begin{equation}
\begin{pmatrix}
  0&\bar p_t n_c\\
  \bar p_t^{-1}&\Tr_{k_4/k_2}(\bar c)
 \end{pmatrix}.
 \label{eq:quartic-interpolation-26}
\end{equation}
With \(\mu_1=1,\mu_2=\lambda|_{K^\times}\), the two diagonal
middle coefficients are those of \(\tau_{\xi\mu_i}\).
On the off-diagonal finite factor, the original generic vector is
\begin{equation}
f_*=\mathsf D(\bar p_t^{-2}E_{21})f,
 \label{eq:quartic-interpolation-27}
\end{equation}
where \(f\) is the unit upper-fixed vector. At residue
\(\diag(a,a)\), its coefficient on a lower
semilinear digit \(z\) is precisely
\begin{equation}
\mathbf1_{\{z=(1+a/a^\sigma)/\bar p_t^2\}}.
 \label{eq:quartic-interpolation-28}
\end{equation}

The residue of the second basis vector is
\(\bar p_t\bar c\); the quadratic equation of \(\bar c\)
immediately gives \eqref{eq:quartic-interpolation-26}. Its diagonal entries are the ordinary
coefficients of \(\mu_1,\mu_2\) on \(U_K^\ell\).
Factoring each diagonal middle matrix into its field multiplier
and normalized semilinear increment identifies the two diagonal
generic vectors and all their radical refinements with the
quadratic types for \(\xi\mu_i\). When the lower \(K\)-matrix
is separated, the field multipliers \(\mu_i(x_i)\) must therefore
be divided out once, as in \eqref{eq:quartic-interpolation-35} below.

The original upper semilinear root with parameter \(Y\) has
character \(\Psi_K(Y/\bar p_t)\), by \eqref{eq:quartic-interpolation-3}.
The normalized upper/lower commutator in the finite representation is
\begin{equation}
\mathsf D(YE_{12})\mathsf D(zE_{21})
 \mathsf D(YE_{12})^{-1}\mathsf D(zE_{21})^{-1}
     =\Psi_K(\bar p_t Yz^\sigma).
 \label{eq:quartic-interpolation-29}
\end{equation}
Since \(\bar p_t\in k^\times\), taking \(z=\bar p_t^{-2}\)
gives exactly the required character. This proves \eqref{eq:quartic-interpolation-27}.
The corresponding field-linear upper root has lower ordinary
coefficient \(1/\bar p_t\), also as required by \eqref{eq:quartic-interpolation-26}.

The basis change from the integral companion embedding to
this split matrix description occurs at depth \(\ell\), so it
cannot be treated as a scalar ordinary approximation. It is an
element of the compact group. Conjugate the representation and the original generic projector by its
implementing operator. Their normalized coefficient is then
unchanged. Thus \eqref{eq:quartic-interpolation-26}--\eqref{eq:quartic-interpolation-29} describe the original projector, with
the depth-\(\ell\) operator retained. The lower Whittaker
character can be written \(x\mapsto\psi_K(T^{-\ell}x/p_t)\):
the alternative denominator
\(p_t+T^\ell\Tr(c)\) changes its value only on
residue upper roots, while the relevant lower upper roots have
positive depth.

For a supported lower factorization the residue lower block is
triangular. A triangular element of the regular quadratic residue
torus is scalar. Hence its diagonal residues agree, and the
necessary lower \(K\)-upper correction has zero residue. The
implementing action of this correction is consequently trivial on
the upper finite representation. On the diagonal scalar residue
\(\diag(a,a)\), the normalized off-diagonal action
fixes \(f\) and sends
\(\mathsf D(zE_{21})\) to
\(\mathsf D((a/a^\sigma)zE_{21})\). This is the diagonal
permutation implementation in the finite-action lemma.
Combining it with \eqref{eq:quartic-interpolation-27} gives \eqref{eq:quartic-interpolation-28}. The nonzero value is one:
operators on the single lower root have no cocycle, since the
product of two matrices proportional to \(E_{21}\) is zero.

\proofstep{2}{Agreement of the Jacquet and compact filters}\hypertarget{proofstep:1420889}{} 
We use the section \eqref{eq:quartic-interpolation-5} with its nontrivial modulation \eqref{eq:quartic-interpolation-3}, and the
references
\(\tau_{\xi\mu_1\vartheta_1}\boxplus
  \tau_{\xi\mu_2\vartheta_2}\).
In the chart \eqref{eq:quartic-interpolation-10}, put \(a_i=\bar x_i\). The normalized reference
Jacquet integral imposes exactly
\begin{equation}
a_1=a_2=a,\qquad
 (L_0)_{\mathrm{sl}}\equiv
       T^\ell(1+a/a^\sigma)/\bar p_t^2
                 \pmod{T^{\ell+1}},
 \label{eq:quartic-interpolation-30}
\end{equation}
including the vanishing of the semilinear coefficients below
\(\ell\). Its value on this filter is one. These are precisely
the restrictions of the generic-line calculation \eqref{eq:quartic-interpolation-26}--\eqref{eq:quartic-interpolation-29}, in addition to the lower
Whittaker support.

Here \(D=\ell\), so \eqref{eq:quartic-interpolation-4} begins at integral depth zero.
Since \(d_{\mathrm{rel}}>0\), every \(V_{\delta,R}\) is a unit. Thus there are no additional
valuation cells, and \eqref{eq:quartic-interpolation-10}--\eqref{eq:quartic-interpolation-13} apply directly.
The original section contains the modulation
\(\chi_P(n_+(S'))\), and the Jacquet integral contains
\(\chi_P(n_+(S))^{-1}\). Their ratio is exactly
\begin{equation*}
\psi_F\!\left(T^{-\ell}
   \{\mathbf p k_1^{-1}Sk_2e_1+\mathbf p S e_1\}\right),
 \end{equation*}
because the difference between \(S'\) and \(k_1^{-1}Sk_2\)
has depth at least \(2\ell+d_{\mathrm{rel}}>\ell\).
Adding the ordinary exponent \eqref{eq:quartic-interpolation-13}, Fourier orthogonality in
\(S\in T^\ell M_2(\OO_F)\) gives
\begin{equation*}
[M_t^{(t)},L_0]+T^\ell
    (M_{a_2}^{(t)}e_1\mathbf p M_{a_1^{-1}}^{(t)}+e_1\mathbf p)
        \equiv0\pmod{T^{\ell+1}} .
 \end{equation*}
The residue matrices are used in the second term.

By \eqref{eq:quartic-interpolation-2}, the field-linear part of that second term is
\((a_2/a_1+1)/\bar p_t\). The commutator in the first term
is purely semilinear. Thus \(a_1=a_2=a\).
The semilinear part of the second term is then
\((1+a/a^\sigma)/\bar p_t\), while commutation with \(M_t^{(t)}\)
multiplies the semilinear coefficient by \(\bar p_t\).
This proves exactly \eqref{eq:quartic-interpolation-30}. On \eqref{eq:quartic-interpolation-30} the \(S\)-character is
identically one; its integral \(V_\ell\), divided by \(V_\ell\),
is one.

Before the last middle digit, the block factorization used in
\eqref{eq:quartic-interpolation-15} shows that the lower
positive-conductor residue torus forces the equal residues just obtained. The last
semilinear digit is evaluated by \eqref{eq:quartic-interpolation-28}, with the same value one.
Every upper correction remaining in the lower factorization has
positive depth, so it changes a semilinear middle digit only in an
ordinary trace-zero term beyond the middle quotient. The factor is therefore the entire lower Whittaker coefficient times
the two diagonal quadratic coefficients, with this exact filter.
All their zero coefficients are retained.

\proofstep{3}{The lower multiplier and its evaluation}\hypertarget{proofstep:1423941}{} 
On the common filter \eqref{eq:quartic-interpolation-30}, the field-linear part of the remaining
lower block is
\begin{equation}
(L_0)_{\mathrm{lin}}\equiv
 T^{d_{\mathrm{rel}}} x_2+T^\ell(1+a/a^\sigma)/\bar p_t^2
                   \pmod{T^{\ell+1}} .
 \label{eq:quartic-interpolation-33}
\end{equation}
It contributes the additional ordinary scalar
\begin{equation}
\mathcal A_\lambda(a)=\Psi_K\!\left((n_c/\bar p_t)(1+a/a^\sigma)\right).
 \label{eq:quartic-interpolation-34}
\end{equation}
The function to substitute for the two variable reference
characters is consequently
\begin{equation}
f_{\lambda,\mathrm{mid}}(x_1,x_2)
  =\mathcal A_\lambda(a)\,
     \frac{W_K(u_-(T^{d_{\mathrm{rel}}} x_2)\diag(x_1,x_2))}
          {\mu_1(x_1)\mu_2(x_2)}
 \quad(\bar x_1=\bar x_2=a),
 \label{eq:quartic-interpolation-35}
\end{equation}
extended by zero on unequal residues. It is a well-defined function
on \(A_\ell^2\). Finite character inversion and the rank-two functional equation give the additional total scalar
\(\Psi_K(n_c/\bar p_t)\).

The identity
\(L_0=T^{d_{\mathrm{rel}}} k_2n_1^{-1}\), together with
\(n_1=I+sE_{12}\) and \eqref{eq:quartic-interpolation-2}, says that its field-linear addition
equals its semilinear addition through degree \(\ell\).
The nonfield part of \(k_2\) enters only at degree
\(d_{\mathrm{rel}}+\ell>\ell\). Substituting \eqref{eq:quartic-interpolation-30} proves \eqref{eq:quartic-interpolation-33}.
Move the additional lower shear to the right of
\(\diag(x_1,x_2)\). Its residue coefficient is
unchanged because \(a_1=a_2\). By \eqref{eq:quartic-interpolation-26} the lower ordinary
character at this level is
\(\Psi_K(\bar p_t n_c\,y)\) on \(1+T^\ell yE_{21}\).
This proves \eqref{eq:quartic-interpolation-34}. The lower shear has determinant one, so no
multiplicative field character has been omitted.

The division in \eqref{eq:quartic-interpolation-35} removes exactly the diagonal lower characters
already included in the two reference quadratic factors of
the generic-line calculation \eqref{eq:quartic-interpolation-26}--\eqref{eq:quartic-interpolation-29}. It divides only nonzero character values, never a
matrix coefficient. The lower diagonal variation under
\(U_K^\ell\) is \(\mu_i\), by the diagonal entries of \eqref{eq:quartic-interpolation-26};
the mixed lower variation has depth \(d_{\mathrm{rel}}+\ell>\ell\).
These facts prove that \eqref{eq:quartic-interpolation-35} descends to \(A_\ell^2\).
The filter \eqref{eq:quartic-interpolation-30} and the common normalization \eqref{eq:quartic-interpolation-6a}
therefore identify one finite coefficient functional, just as in
the unit-matrix comparison \eqref{eq:quartic-interpolation-18}.

Let \(u_H=p_t+T^\delta v^\sigma\). For the finite unit
functional take \(\xi(T)=\lambda(T)=\zeta(T)=1\).
As in the preceding lemma use generic \(z_i\) in the convergence
range. The two branches for each \(i\) still have Swans \(m,h\)
since \(\Sw(\mu_i)\le\ell<h\). Their factor at \(\psi_m\)
therefore contributes \(z_i^{m+h-2m}=z_i^{-\delta}\), exactly
the extracted central power. After cancellation we write
\(\vartheta_i(T)=1\) in the remaining character sums.
The independent rank-two reference factors give its character
transform as
\begin{equation*}
H_{\mathrm{hi}}\,
 \prod_{i=1}^2
   \vartheta_i(u_H)^{-1}
   \eps_K(1/2,\zeta\mu_i\vartheta_i,\psi_K),
 \qquad
 H_{\mathrm{hi}}
  =\eps_K(1/2,\zeta_H,\psi_K)
    \eps_K(1/2,\zeta_H\lambda|_K,\psi_K).
 \end{equation*}
Each varying \(\vartheta_i\) has Swan at most \(\ell-1\);
the exact high Tate ratio is therefore evaluation at \(u_H^{-1}\).
The high centres of \(\zeta_H\mu_i\) agree modulo \(T^\ell\),
which is exactly the precision seen by these characters.

Expanding the two low Tate sums, with counting measure and
normalization \(Q^{-(h+1)}\), gives
\(x_i=(u_Hs_i)^{-1}\), where
\(s_i\in\OO_K^\times/U_K^{h+1}\), and weight
\begin{equation*}
\psi_K(T^{-h}(s_1+s_2))
       \prod_{i=1}^2(\zeta\mu_i)(s_i)^{-1}.
 \end{equation*}
After substitution of \eqref{eq:quartic-interpolation-35}, the \(\mu_i(s_i)\) cancel, while
\(\mu_1(u_H)\mu_2(u_H)=\lambda(u_H)\) cancels the lower
central scalar \(\lambda(u_H)^{-1}\).
Averaging the free last unit digit in each \(s_i\) forces
\(\bar s_i=\bar v\): the exponent of that digit is the
nondegenerate pairing with \(\bar s_i+\bar v\).
All lower coefficients and the \(\mu_i\) are trivial on this
last digit since \(h>\ell\). Consequently
\begin{equation}
a=(\bar p_t\bar v)^{-1},\qquad a/a^\sigma=\bar v^\sigma/\bar v.
 \label{eq:quartic-interpolation-38}
\end{equation}

The remaining inverse lower matrix has diagonal entries
\(s_1,s_2\) and lower entry \(T^{d_{\mathrm{rel}}}/u_H\).
The slice in Lemma~\ref{lem:rank-two-gj-slice} uses \(T^{d_{\mathrm{rel}}}/p_t\).
Their difference has degree exactly \(d_{\mathrm{rel}}+\delta=\ell\)
and residue coefficient \(\bar v^\sigma/\bar p_t^2\).
Factoring it as a lower increment on the right of the inverse
matrix, at \(\bar s_1=\bar v\), gives the ordinary scalar
\begin{equation}
\mathcal B_\lambda(v)=\Psi_K\!\left((n_c/\bar p_t)
                       \bar v^\sigma/\bar v\right).
 \label{eq:quartic-interpolation-39}
\end{equation}
This follows from the same lower entry \(\bar p_t n_c\) in
\eqref{eq:quartic-interpolation-26}; the factor \(\bar v^{-1}\) comes from that diagonal
entry of the inverse matrix. The factorization is exact modulo
\(T^{\ell+1}\), which is the lower character precision.

Equations \eqref{eq:quartic-interpolation-34}, \eqref{eq:quartic-interpolation-38}, and \eqref{eq:quartic-interpolation-39} now give
\begin{equation*}
\mathcal A_\lambda(a)\mathcal B_\lambda(v)=\Psi_K(n_c/\bar p_t).
 \end{equation*}
Lemma~\ref{lem:rank-two-gj-slice} evaluates the remaining sum,
with its counting measure and sign \((-1)^h\). The quartic central extraction contributes
\((-1)^\delta\), so their product is
\((-1)^{h+\delta}=(-1)^m=1\).
This is the extra scalar in
Proposition~\ref{prop:quadratic-midpoint-tate}.

\end{proof}

\subsubsection{The interpolated quadratic comparison}

\begin{theorem}[Quadratic comparison by interpolation]
\label{thm:quartic-crossing-comparison}
Let \(L/K/F\), \(\Gamma=\lambda(\xi\circ N_{L/K})\), and
\(\eta=\xi^{-1}\zeta\) be as in
Definition~\ref{def:quartic-strict-gap-data}.
Assume that \(\lambda\) is regular, with \(\bar c\notin k_2\)
when \(h_0>0\), and regular tame restriction when \(h_0=0\).
Write \(m=2\ell-1+\kappa\), \(\kappa\in\{0,1\}\), and
assume either
\begin{equation*}
0\le h_0<\ell\le h<m,
 \qquad\text{or}\qquad
 m=2\ell,\quad h_0=\ell<h<m.
\end{equation*}
For the canonical quartic representation \(\pi_\Gamma\) and
the quadratic test \(\tau_\eta\), all \(s\), and every nontrivial
additive character \(\psi\) of \(F\),
\begin{equation*}
L(s,\pi_\Gamma\times\tau_\eta)
   =L(s,\Sigma_{\Gamma,\eta})=1,\qquad
 \eps_F(s,\pi_\Gamma\times\tau_\eta,\psi)
   =\eps_F(s,\Sigma_{\Gamma,\eta},\psi).
\end{equation*}
The Euler factors of the duals are also one. The common pair
Swan conductor is \(4(m+h)\).
\end{theorem}
\begin{proof}
If \(u\)
is unramified on \(K^\times\), the replacement
\begin{equation*}
\xi\longmapsto\xi u,\qquad
 \lambda\longmapsto\lambda/(u\circ N_{L/K}),\qquad
 \zeta\longmapsto\zeta u
\end{equation*}
does not change \(\Gamma\) or \(\eta\). Choose \(u\) to make
\(\xi(T)=1\). Independent unramified twists of the quartic
representation and the quadratic test then normalize
\(\Gamma(T)=\eta(T)=1\), hence
\(\lambda(T)=\zeta(T)=1\), without changing any compact
character or coefficient.

The conductor calculation in the proof of
Lemma~\ref{lem:quartic-reference-functional} gives Swan
\(4(m+h)\). At the fixed residue-character differential, the
exact common uniformizer monomial is
\begin{equation*}
\bigl(\Gamma(T)\eta(T)^2\bigr)^{m+h}
       =\bigl(\lambda(T)\zeta(T)^2\bigr)^{m+h}
       =\upsilon^{m+h}.
\end{equation*}
Indeed an unramified twist of either \(F\)-representation has
pair exponent \(4(m+h)\); its inducing-label values change
by the fourth power for \(\Gamma(T)\) and the square for
\(\eta(T)\). For the character \(\psi_m\), determinant
covariance subtracts \(2m\) from the exponent of \(\upsilon\),
giving exactly \(\upsilon^{-\delta}\). Thus the preceding
normalization loses no information and introduces no choice
of a root of a uniformizer value into the result.

For \(h_0<\ell\), finite character inversion in
Lemma~\ref{lem:quartic-reference-functional}, with counting
measure, gives
\begin{equation*}
\begin{split}
\mathcal L_{\mathrm{int}}(f_\lambda)
={}&\eps_K(1/2,\zeta_H,\psi_K)^2 Q^{-(h+1)}
 \sum_{s_1,s_2\in\OO_K^\times/U_K^{h+1}}
 \zeta(s_1s_2)^{-1}\psi_K(T^{-h}(s_1+s_2))\\
&\qquad{}\times
 f_\lambda((u_Hs_1)^{-1},(u_Hs_2)^{-1}).
\end{split}
\end{equation*}
Factoring out the central unit \(u_H^{-1}\) gives
\(\lambda(u_H)^{-1}\) and the inverse matrix with diagonal
entries \(s_1,s_2\) and lower entry \(T^{h-h_0}/u_H\).
Replacing that lower entry by \(T^{h-h_0}/p_t\) changes it
only at depth
\((h-h_0)+\delta=D>h_0\), so the lower coefficient is
unchanged. Lemma~\ref{lem:rank-two-gj-slice} now gives its
value and the sign \((-1)^h\).
The central extraction contributes \((-1)^\delta\); their
product is \((-1)^m\).
Restoring the exact uniformizer monomial yields
\begin{equation*}
\begin{split}
\eps_F(s,\pi_\Gamma\times\tau_\eta,\psi_F)
={}&(-1)^m\lambda(T^m/u_H)\,
  \eps_K(s,\zeta_H,\psi_K)^2\\
&\qquad{}\times
  \eps_K(s,\Pi_\lambda\otimes(\zeta\circ\det),\psi_K).
\end{split}
\end{equation*}
In the second range,
Lemma~\ref{lem:quartic-midpoint-functional} gives instead
\begin{equation*}
\begin{split}
\eps_F(s,\pi_\Gamma\times\tau_\eta,\psi_F)
={}&\Psi_K(n_c/\bar p_t)\,
 \eps_K(s,\zeta_H,\psi_K)
 \eps_K(s,\zeta_H\lambda|_{K^\times},\psi_K)\\
&\qquad{}\times
 \eps_K(s,\Pi_\lambda\otimes(\zeta\circ\det),\psi_K).
\end{split}
\end{equation*}
Both expressions have exactly the uniformizer monomial
\(\upsilon^{m+h}\) just computed. Their \(s\)-dependence
is \(q^{-4(m+h)(s-1/2)}\).

On the Weil side, Mackey
decomposition gives the two characters
\(\lambda(\zeta_H\circ N_{L/K})\) and
\(\lambda(\zeta\circ N_{L/K})\) over \(L\).
The two induction constants for \(L/F\) cancel.
The rank-two comparison gives
\begin{equation*}
\eps_L(s,\lambda(\zeta\circ N_{L/K}),\psi_L)
   =-\eps_K(s,\Pi_\lambda\otimes\zeta,\psi_K).
\end{equation*}
For the high character, induction in the unramified quadratic
extension \(L/K\) gives
\begin{equation*}
\eps_L(s,\zeta_H\circ N_{L/K},\psi_L)
   =(-1)^{m+1}\eps_K(s,\zeta_H,\psi_K)^2.
\end{equation*}
When \(h_0<\ell\), summing first over the high ordinary
principal units in the finite Tate integral restricts the
unit argument to \(u_H\bmod U_L^\ell\). The lower character
is trivial on \(U_L^\ell\); at even top it also changes no
middle refinement. The exact twist ratio is therefore
\(\lambda(T^m/u_H)\). This gives the first expression,
including its sign. At \(m=2\ell,h_0=\ell\), apply
Proposition~\ref{prop:quadratic-midpoint-tate} with high
character \(\zeta_H\), whose leading residue is \(\bar p_t\).
It gives exactly the second expression.

The two Mackey branches have positive conductors \(h,m\),
so their Euler factors and their duals are one. On the
automorphic side the two supercuspidal ranks are different,
so the local Rankin--Selberg Euler factors and their duals
are one. The determinants agree by the canonical central-character normalization; additive-character covariance
therefore gives the assertion for every \(\psi\).
Throughout, \(\Gamma\) is the Weil inducing label and
\(\omega_{\pi_\Gamma}(T)=-\Gamma(T)\); the corresponding
extended field character in the algebraic-induction convention
is \(\nu_4\Gamma\). No change of that sign is made.
\end{proof}

\subsection{Depth-zero unramified quadratic tests}

\begin{definition}[Finite sums for the quadratic tower]
\label{def:depth-zero-finite-sums}
Let \(k_2/k\) and \(k_4/k\) be the extensions of the residue field
\(k\) of degrees two and four. Put \(q=|k|\), first use the canonical
residue character \(\Psi\), and define the unnormalized Kloosterman sum
\[
 \operatorname{Kl}_k(a)=\sum_{r\in k^\times}\Psi(r+a/r).
\]
Thus \(\operatorname{Kl}_k(0)=-1\),
\(\sum_{a\in k}\operatorname{Kl}_k(a)=0\), and
\(\operatorname{Kl}_k(a^2)=\operatorname{Kl}_k(a)\).

Fix \(x\in k_4^\times\), and write
\[
 f_x(Z)=\prod_{i=0}^3(Z-x^{q^i})
       =Z^4+c_3Z^3+c_2Z^2+c_1Z+n.
\]
Choose \(w\in k_2^\times\) with \(N_{k_2/k}w=n\), and put
\(\tau_w=\Tr_{k_2/k}w\).
Define
\[
 H(B,Y)=Y^2+c_3Y+c_2+nB^2+c_1B+\tau_w(1+BY),
\]
\begin{equation}
\label{eq:depth-zero-finite-2}
\mathcal S(x,w)=
 \sum_{\substack{r\in k^\times,\ B,Y\in k\\1+BY\ne0}}
 \Psi\left(\frac Yr+\frac{rH(B,Y)}{n(1+BY)}\right),
\end{equation}
and
\begin{equation}
\label{eq:depth-zero-finite-3}
\mathcal T(x,w)=
 \sum_{\substack{U\in k_4^\times\\
 (N_{k_4/k_2}U)^{q-1}=w/(N_{k_4/k_2}x)^q}}
 \Psi\left(\Tr_{k_4/k}(U+x^{-1}U^{-1})\right).
\end{equation}
\end{definition}

\begin{lemma}[A finite identity for quartic and quadratic fields]
\label{lem:depth-zero-finite-identity}
For the data of Definition~\ref{def:depth-zero-finite-sums},
\[
\begin{aligned}
 \mathcal T(x,w)-\mathcal S(x,w)
 ={}&-q\mathbf1_{w\in k^\times}
       \operatorname{Kl}_k(c_1/n+c_3/w)\\
 &-q\mathbf1_{x\in k^\times}
       \operatorname{Kl}_k(\tau_w/x^3)\\
 &+q^2\mathbf1_{x\in k_2\setminus k,\ w=N_{k_2/k}x}.
\end{aligned}
\]
Each Kloosterman term is understood to be zero unless its indicated
field-membership condition holds.
\end{lemma}
\begin{proof}
\proofstep{1}{Kloosterman sums on projective classes}\hypertarget{proofstep:1437227}{} 
Set
\[
 u=\Tr_{k_4/k_2}x,\qquad v=N_{k_4/k_2}x.
\]
Then
\[
 c_3=u+u^q,\quad c_2=v+v^q+uu^q,\quad
 c_1=uv^q+u^qv,\quad n=vv^q.
\]

Choose \(d_0\in k_2^\times\) with \(d_0^{q-1}=w/v^q\). Put
\[
 L_1(U)=\Tr_{k_4/k}U,
 \qquad L_2(U)=\Tr_{k_4/k}(x^{-q^2}U/d_0).
\]
The projective quadric
\[
 \mathcal Q(k)=
 \{U\in k_4^\times:N_{k_4/k_2}U\in d_0k^\times\}/k^\times
\]
has \(q^2+1\) points. Let \(C_t\) count its points with
\[
 L_1(U)L_2(U)=tN_{k_4/k_2}U/d_0,
\]
and let \(N_{00}\) count the points on which both linear forms vanish.
Let
\[
 D_t=\#\{(B,Y)\in k^2:1+BY\ne0,
                  \ YH(B,Y)=nt(1+BY)\},
\]
and let \(M_{00}\) be the number of roots in \(k\) of
\begin{equation}
\label{eq:depth-zero-finite-5}
nB^2+c_1B+c_2+\tau_w=0.
\end{equation}
Summing the projective scale gives
\begin{equation}
\label{eq:depth-zero-finite-6}
\mathcal T=\sum_t C_t\operatorname{Kl}_k(t)+qN_{00},
 \qquad
 \mathcal S=\sum_t D_t\operatorname{Kl}_k(t)+qM_{00}.
\end{equation}
Indeed \(\sum_{r\ne0}\Psi(ar+b/r)=\operatorname{Kl}_k(ab)\),
except when \(a=b=0\), when the sum is larger by \(q\).

For \(t\ne0\), define
\(t_H=c_1/n+c_3/w\) when \(w\in k\), and
\(t_I=\tau_w/x^3\) when \(x\in k\). Then
\begin{equation}
\label{eq:depth-zero-finite-7}
\begin{aligned}
 C_t-D_t={}&1+\mathbf1_{w\in k}+\mathbf1_{x\in k}\\
 &-q\mathbf1_{w\in k}\mathbf1_{t=t_H}
  -q\mathbf1_{x\in k}\mathbf1_{t=t_I}.
\end{aligned}
\end{equation}

\proofstep{2}{The quadratic-form calculation}\hypertarget{proofstep:1438726}{} 

Choose \(e\in k_2\) with \(\Tr_{k_2/k}e=1\), and put
\(\kappa_0=N_{k_2/k}e\). Thus \(e^2+e=\kappa_0\) and
\(\Psi(\kappa_0)=-1\). Write
\[
 u/v=b_1+b_0e,\quad d_0=a'+ae,\quad
 1/(vd_0)=c'+ce,
\]
with coefficients in \(k\), and set
\[
 A_{\mathrm p}=ac,\quad B_{\mathrm p}=ac'+a'c,\quad C_{\mathrm p}=a'c',\quad R_{\mathrm p}=C_{\mathrm p}+\kappa_0A_{\mathrm p}.
\]
Multiplication in \(k_2\) gives
\begin{equation}
\label{eq:depth-zero-finite-8}
\begin{gathered}
 b_0=c_1/n,\qquad B_{\mathrm p}=\tau_w/n,\qquad
 A_{\mathrm p}=(v+v^q+\tau_w)/n,\\
 1/v=R_{\mathrm p}+(A_{\mathrm p}+B_{\mathrm p})e,\qquad
 N_{k_2/k}(u/v)=b_1^2+b_0b_1+\kappa_0b_0^2,\\
 c_3/n=b_1(A_{\mathrm p}+B_{\mathrm p})+b_0R_{\mathrm p},\qquad
 1/n=R_{\mathrm p}^2+(A_{\mathrm p}+B_{\mathrm p})R_{\mathrm p}+\kappa_0(A_{\mathrm p}+B_{\mathrm p})^2.
\end{gathered}
\end{equation}
For example \(B_{\mathrm p}=\Tr_{k_2/k}(d_0/(v^qd_0^q))
=\Tr_{k_2/k}(1/w)\).

Insert the additive delta function on \(k_2\) in the equation
\(N_{k_4/k_2}U=(d_0/t)L_1(U)L_2(U)\). For \(a_0\in k_2^\times\), the
resulting quadratic form is
\[
 Q_{a_0}(U)=\Tr_{k_2/k}(a_0N_{k_4/k_2}U)
       +c_{a_0}L_1(U)L_2(U),\qquad
 c_{a_0}=\Tr_{k_2/k}(a_0d_0/t).
\]
The unperturbed norm form has Gauss sum \(-q^2\), since
\[
 \sum_{U\in k_4}\Psi\bigl(\Tr_{k_2/k}
             (a_0N_{k_4/k_2}U)\bigr)
 =1+(q^2+1)\sum_{z\in k_2^\times}
             \Psi\bigl(\Tr_{k_2/k}(a_0z)\bigr)
 =-q^2.
\]
Its polar pairing
is \(\Tr_{k_4/k}(a_0UV^{q^2})\); the representing vectors
of \(L_1,L_2\) are \(1/a_0\) and \(x^{-1}/(a_0d_0)\). Their
quadratic values and mutual pairing are
\[
 A_{a_0}=\Tr_{k_2/k}(1/a_0),\quad
 C_{a_0}=\Tr_{k_2/k}(1/(va_0d_0^2)),\quad
 B_{a_0}=\Tr_{k_2/k}(u/(va_0d_0)).
\]
If \(c_{a_0}\ne0\), the two-dimensional Fourier identity gives
\begin{equation}
\label{eq:depth-zero-finite-9}
\sum_U\Psi(Q_{a_0}(U))
 =-q\sum_{r,s\in k}\Psi\left(A_{a_0}r^2+C_{a_0}s^2+
                    (B_{a_0}+c_{a_0}^{-1})rs\right).
\end{equation}
This is
\(-q^2\Psi(\sqrt{A_{a_0}C_{a_0}}/
(B_{a_0}+c_{a_0}^{-1}))\) when the denominator is nonzero. If the
denominator is zero, it is \(-q^3\) when both diagonal coefficients
vanish, and zero otherwise. If \(c_{a_0}=0\), it is \(-q^2\).

With \(Q_0=0\), the exact delta-function count is
\[
 C_t=\frac{q^{-2}\displaystyle\sum_{a_0\in k_2}
                  \sum_{U\in k_4}\Psi(Q_{a_0}(U))-1}{q-1}.
\]
These values are constant on every \(k^\times\)-line of \(a_0\).
There is one line with \(\Tr_{k_2/k}(a_0d_0)=0\). On the others,
normalize \(a_0d_0=e+Z\), with \(Z\in k\), and put
\[
 R(Z)=tZ^2+(t+b_0)Z+(t\kappa_0+b_1),\qquad
 P(Z)=A_{\mathrm p}Z^2+B_{\mathrm p}Z+C_{\mathrm p}.
\]
Equation \eqref{eq:depth-zero-finite-9}, including its degenerate values, gives
\begin{equation}
\label{eq:depth-zero-finite-10}
C_t=q-\sum_{R(Z)\ne0}\Psi(P(Z)/R(Z)^2)-qH_t,
\end{equation}
where
\[
 H_t=\#\{Z\in k:R(Z)=0,\ aZ+a'=cZ+c'=0\}.
\]
The last two linear equations require \(vd_0^2\in k\), equivalently
\(w\in k\). If \(\Tr_{k_2/k}d_0\ne0\), their normalized
solution is \(e+Z=d_0/\Tr_{k_2/k}d_0\), and the remaining
equation is
\[
 t=(\Tr_{k_2/k}d_0)\Tr_{k_2/k}(u/(vd_0))
   =c_1/n+c_3/w.
\]
If \(\Tr_{k_2/k}d_0=0\), then \(v\in k\) and this last value
is zero. As \(t\ne0\), in all cases
\begin{equation}
\label{eq:depth-zero-finite-11}
H_t=\mathbf1_{w\in k}\mathbf1_{t=t_H}.
\end{equation}

\proofstep{3}{The changes of variables and exceptional fibers}\hypertarget{proofstep:1442361}{} 

Consider the weighted projective degree-four compactifications of
\[
 \mathcal D_t:\ Y^2+R(Z)Y=P(Z),\qquad
 \mathcal D_t^{\kappa_0}:\ Y^2+R(Z)Y=P(Z)+\kappa_0R(Z)^2.
\]
The first has two \(k\)-points at infinity, the second none. Their
point counts sum to \(2q+2\), also at zeros of \(R\). Equation \eqref{eq:depth-zero-finite-10}
therefore gives
\begin{equation}
\label{eq:depth-zero-finite-12}
C_t=\#\mathcal D_t^{\kappa_0}(k)-qH_t.
\end{equation}
Set \(b=t+b_0\), \(c_0=t\kappa_0+b_1\). The substitution
\[
 X=tY+A_{\mathrm p},\qquad Y_1=tXZ
\]
is bijective away from \(X=0\) between \(\mathcal D_t\) and
\begin{equation}
\label{eq:depth-zero-finite-13}
E_t^{(0)}:\quad
 Y_1^2+(bX+bA_{\mathrm p}+tB_{\mathrm p})Y_1
 =X^3+c_0tX^2+(A_{\mathrm p}^2+c_0tA_{\mathrm p}+C_{\mathrm p}t^2)X.
\end{equation}
Write \(a_3^{(0)}=bA_{\mathrm p}+tB_{\mathrm p}\),
\(a_4^{(0)}=A_{\mathrm p}^2+c_0tA_{\mathrm p}+C_{\mathrm p}t^2\), and
\(I_t=\mathbf1_{a_3^{(0)}=a_4^{(0)}=0}\). Direct counts at \(X=0\)
give
\begin{equation}
\label{eq:depth-zero-finite-14}
\#\mathcal D_t(k)=\#E_t^{(0)}(k)+qI_t.
\end{equation}
If \(a_3^{(0)}\ne0\), the exceptional affine sets have respectively
one and two points. If \(a_3^{(0)}=0\ne a_4^{(0)}\), they have zero
and one point. The extra point at infinity of \(\mathcal D_t\)
accounts for both differences. If both coefficients vanish, its
exceptional affine set is a line of \(q\) points, while the
Weierstrass equation has one point there. Thus \eqref{eq:depth-zero-finite-14} holds even for
singular or reducible equations.

Translate \(X\) by \(A_{\mathrm p}\) in \eqref{eq:depth-zero-finite-13}, then take its quadratic twist by
\(\kappa_0\): on \(Y_1^2+(a_1X+a_3)Y_1=F(X)\), this adds
\(\kappa_0(a_1X+a_3)^2\) to \(F(X)\). Finally substitute
\[
 Y_1\longmapsto Y_1+b_1X+tR_{\mathrm p}.
\]
The identities \eqref{eq:depth-zero-finite-8} give exactly
\begin{equation}
\label{eq:depth-zero-finite-15}
E_t:\quad
 Y_1^2+(t+c_1/n)XY_1+(t\tau_w/n)Y_1
 =X^3+\frac{c_2+\tau_w}{n}X^2+\frac{tc_3}{n}X+\frac{t^2}{n}.
\end{equation}
In detail, the new coefficients of \(X^2,X,1\) are
\[
 A_{\mathrm p}+N_{k_2/k}(u/v),\quad t\bigl(b_1(A_{\mathrm p}+B_{\mathrm p})+b_0R_{\mathrm p}\bigr),\quad
 t^2\bigl(C_{\mathrm p}A_{\mathrm p}+\kappa_0B_{\mathrm p}^2+R_{\mathrm p}^2+B_{\mathrm p}R_{\mathrm p}\bigr),
\]
which equal the three coefficients in \eqref{eq:depth-zero-finite-15}.
The point counts of a Weierstrass equation and this quadratic twist
sum to \(2q+2\): for every finite \(X\), the two quadratic equations
have a total of two roots, and both equations have one point at
infinity. This holds without nonsingularity. From \eqref{eq:depth-zero-finite-12}--\eqref{eq:depth-zero-finite-14},
\begin{equation}
\label{eq:depth-zero-finite-16}
C_t=\#E_t(k)-q(I_t+H_t).
\end{equation}

The two equations defining \(I_t\) are equivalent to
\[
 (A_{\mathrm p}/t)^2+(u/v)(A_{\mathrm p}/t)+1/v=0\quad\hbox{in }k_2.
\]
Its roots are \(x^{-1}\) and \(x^{-q^2}\). Since \(A_{\mathrm p}/t\in k\), this
requires \(x\in k\); it then says \(t=\tau_w/x^3\). Therefore
\begin{equation}
\label{eq:depth-zero-finite-17}
I_t=\mathbf1_{x\in k}\mathbf1_{t=t_I}.
\end{equation}

The map
\[
 (B,Y)\longmapsto (X,Y_1)=(t/Y,tB/Y)
\]
identifies the pairs counted by \(D_t\) with the affine points of
\eqref{eq:depth-zero-finite-15} satisfying \(X\ne0\) and \(X^2+tY_1\ne0\). At \(X=0\), the
equation is equivalent to \(z^2+\tau_w z+n=0\); it has one root in
\(k\) if \(w\in k\), none otherwise. The excluded points with
\(X\ne0\) and \(X^2+tY_1=0\) correspond to roots of \(f_x(Y)\) in
\(k\), so there is one precisely when \(x\in k\). Including the
single point at infinity gives
\begin{equation}
\label{eq:depth-zero-finite-18}
D_t=\#E_t(k)-1-\mathbf1_{w\in k}-\mathbf1_{x\in k}.
\end{equation}
Equations \eqref{eq:depth-zero-finite-11}, \eqref{eq:depth-zero-finite-16}, \eqref{eq:depth-zero-finite-17}, and \eqref{eq:depth-zero-finite-18} prove \eqref{eq:depth-zero-finite-7}.

\proofstep{4}{The simultaneous-zero terms}\hypertarget{proofstep:1446386}{} 

The remaining simultaneous-zero counts satisfy
\begin{equation}
\label{eq:depth-zero-finite-19}
N_{00}-M_{00}=q\mathbf1_{x\in k_2\setminus k,\ w=N_{k_2/k}x}.
\end{equation}

First suppose \(x\notin k_2\), so \(u\ne0\). The common
kernel of \(L_1,L_2\) consists of
\[
 U=z+(vd_0/u)r+(z/u)x,\qquad z,r\in k.
\]
Thus \(N_{00}\) is the number of projective zeros of
\(A'z^2+B'zr+C'r^2\), where
\[
 A'=\Tr_{k_2/k}(v/(u^2d_0)),\quad
 B'=\Tr_{k_2/k}(v/u),\quad C'=\Tr_{k_2/k}(v^2d_0/u^2).
\]
Put \(p_x=v/u^2\), \(z_x=v/u\). Irreducibility of
\(Z^2+uZ+v\) over \(k_2\) gives
\(\Tr_{k_2/\mathbb F_2}p_x=1\). Direct expansion gives
\[
 A'C'=\Tr_{k_2/k}(z_x^2p_x)+N_{k_2/k}(p_x)\tau_w,
 \qquad c_1=N_{k_2/k}(u)B'.
\]
If \(B'\ne0\), the difference of the two Arf arguments is
\[
\frac{A'C'}{(B')^2}+\frac{n(c_2+\tau_w)}{c_1^2}
 =\Tr_{k_2/k}p_x+
         \frac{N_{k_2/k}z_x}{(\Tr_{k_2/k}z_x)^2}.
\]
Both terms on the right have absolute trace one, the second because
\(z_x/\Tr_{k_2/k}z_x\) has trace one from \(k_2\). Therefore the
binary projective equation and \eqref{eq:depth-zero-finite-5} have equal counts, each zero or
two. If \(B'=0\), equation \eqref{eq:depth-zero-finite-5} has one root. The binary form also
has one root unless \(A'=C'=0\). But \(z_x\in k^\times\), and
\(C'=z_x^2\Tr_{k_2/k}d_0=0\) would imply \(d_0\in k\).
Then \(A'=0\) would imply \(p_x\in k\), a contradiction. The counts
again agree.

If \(x\in k_2\), then \(u=c_1=c_3=0\), so \(M_{00}=1\). The two
linear forms are independent unless \(w=N_{k_2/k}x\). In the
independent case their common kernel is \(k_2\subset k_4\), and its norm
condition gives one projective point. In the dependent case take
\(d_0=x^{-1}\). There is again one point with
\(\Tr_{k_4/k_2}U=0\). For the other points normalize this
trace to one. They are the roots of \(Z^2+Z+r/x\),
\(r\in k^\times\), whose absolute Artin--Schreier trace over \(k_2\)
is one. If \(x\in k\), there are none. Otherwise exactly \(q/2\)
values of \(r\) qualify, each with two roots. This proves \eqref{eq:depth-zero-finite-19}.

\proofstep{5}{The zero level and additive characters}\hypertarget{proofstep:1448612}{} 

The total level counts are
\[
 \sum_t C_t=q^2+1,\qquad \sum_t D_t=q^2-q+1.
\]
Consequently \eqref{eq:depth-zero-finite-7} determines the zero level exactly:
\[
 C_0-D_0=1+\mathbf1_{w\in k}+\mathbf1_{x\in k}
 -q\mathbf1_{w\in k}\mathbf1_{t_H=0}
 -q\mathbf1_{x\in k}\mathbf1_{t_I=0}.
\]
Using \(\operatorname{Kl}_k(0)=-1\) and
\(\sum_{t\ne0}\operatorname{Kl}_k(t)=1\) in \eqref{eq:depth-zero-finite-6} now gives
\[
 \mathcal T-\mathcal S
 =-q\mathbf1_{w\in k}\operatorname{Kl}_k(t_H)
  -q\mathbf1_{x\in k}\operatorname{Kl}_k(t_I)
  +q(N_{00}-M_{00}).
\]
Substitution of \eqref{eq:depth-zero-finite-19} proves the identity for the canonical character.

For \(\Psi_c(a)=\Psi(ca)\), \(c\in k^\times\), replace the
parameters by \(x'=c^{-2}x\), \(w'=c^{-4}w\). In \eqref{eq:depth-zero-finite-3} use
\(U'=cU\). In \eqref{eq:depth-zero-finite-2} use
\(Y'=c^{-2}Y\), \(B'=c^2B\), \(r'=c^{-3}r\). These substitutions
multiply each original phase by \(c\). Both Kloosterman arguments
scale by \(c^2\), exactly the effect of replacing \(\Psi\) by
\(\Psi_c\), and the field-membership indicators are unchanged. The
identity therefore holds for every nontrivial additive character.
\end{proof}

\subsubsection{The depth-zero Rankin--Selberg factor}

\begin{theorem}[Depth-zero quartic representations and tame quadratic tests]
\label{thm:depth-zero-quartic-quadratic}
Let \(F=k((T))\) have characteristic two, and let \(L/F\) and \(K/F\)
be the unramified extensions of degrees four and two. Let
\(\Gamma:L^\times\to\C^\times\) and
\(\eta:K^\times\to\C^\times\) be regular tame quasi-characters.
Let \(\pi_\Gamma\) be the canonical depth-zero supercuspidal representation
of \(\GL_4(F)\) attached to \(\Gamma\), and let
\(\tau_\eta\) be the canonical depth-zero supercuspidal representation
of \(\GL_2(F)\) attached to \(\eta\).
Put
\[
 \Sigma_\Gamma=\Ind_{W_L}^{W_F}\Gamma,
 \qquad
 \Sigma_\eta=\Ind_{W_K}^{W_F}\eta.
\]
For every \(s\in\C\) and every nontrivial additive character
\(\psi\) of \(F\),
\[
 \eps(s,\pi_\Gamma\times\tau_\eta,\psi)
 =\eps(s,\Sigma_\Gamma\otimes\Sigma_\eta,\psi).
\]
The two \(L\)-factors and the two dual \(L\)-factors are one.
The equality also holds for the dual pair and includes arbitrary values
of \(\Gamma(T)\) and \(\eta(T)\).
\end{theorem}

\begin{proof}
Write \(q=|k|\), and denote the residue fields of \(K,L\) by \(k_2,k_4\).
Let \(\theta_4,\theta_2\) be the restrictions of \(\Gamma,\eta\) to
the constant units. We use the canonical residue character \(\Psi\) of
Definition~\ref{def:depth-zero-finite-sums}, and first take
\[
 \psi_F\left(\sum_j a_jT^j\right)=\Psi(a_0),
 \qquad
 \Psi_i=\Psi\circ\Tr_{k_i/k}.
\]
All additive measures are self-dual, so
\(\vol(\OO_F)=q^{1/2}\).
For a character \(\vartheta\) of \(k_4^\times\), write
\[
 G_4(\vartheta)=
 \sum_{z\in k_4^\times}\vartheta(z)^{-1}\Psi_4(z).
\]

\proofstep{1}{Arithmetic factor as two Gauss sums}\hypertarget{proofstep:1451520}{} 
Mackey decomposition expresses
\(\Sigma_\Gamma\otimes\Sigma_\eta\) as the direct sum of the two
degree-four inductions of
\(\Gamma(\eta\circ N_{L/K})\) and
\(\Gamma(\eta^\sigma\circ N_{L/K})\), where \(\sigma\) is the
nontrivial element of \(\Gal(K/F)\).
Both unit restrictions are nontrivial: otherwise \(\theta_4\) would
factor through \(N_{k_4/k_2}\), contradicting its regularity.
Thus both tensor Euler factors are one. Each rank-one Tate factor
over \(L\) is \(q^{-2}\) times its Gauss sum. The two unramified
degree-four induction constants are \(-1\), so they cancel. Hence
\begin{equation}
\label{eq:depth-zero-arithmetic-factor}
 \eps(s,\Sigma_\Gamma\otimes\Sigma_\eta,\psi_F)
 =q^{-4}
 G_4\!\left(\theta_4(\theta_2\circ N_{k_4/k_2})\right)
 G_4\!\left(\theta_4(\theta_2^q\circ N_{k_4/k_2})\right).
\end{equation}
The tensor product has Artin conductor eight. Since \(\psi_F\)
is trivial on \(T\OO_F\) and nontrivial on \(\OO_F\),
the spectral exponent is zero. The uniformizer values likewise
have exponent zero.

\proofstep{2}{The local and finite integrals}\hypertarget{proofstep:1452589}{} 
Let \(\rho_4,\rho_2\) be the Green cuspidal representations of
\(\GL_4(k),\GL_2(k)\) attached to
\(\theta_4,\theta_2\).
For \(r=2,4\), let \(U_r\) be the upper unitriangular group and put
\[
 \Psi_r^U(u)=\Psi\!\left(\sum_{i=1}^{r-1}u_{i,i+1}\right),
 \qquad
 J_r(g)=\frac{1}{|U_r|}
   \sum_{u\in U_r}\Psi_r^U(u)^{-1}\tr\rho_r(gu).
\]
The generic idempotent has rank one, so \(J_r(1)=1\).
Set
\[
 A(g)=\begin{pmatrix}0&I_2\\g&0\end{pmatrix},
 \qquad
 \gamma_{4,2}=
 \sum_{g\in U_2\backslash\GL_2(k)}
       J_4(A(g))J_2(g).
\]
The unequal-rank local/finite comparison
of Lemma~\ref{lem:loc-finite}, with this Bessel normalization, gives
\[
 \eps(s,\pi_\Gamma\times\tau_\eta,\psi_F)
 =q^{2(4-2-1)/2}\gamma_{4,2}
 =q\gamma_{4,2}.
\]
Here the automorphic Euler factors are one because the two
supercuspidal ranks are distinct.
The compact-induction Whittaker functions restrict to \(J_4,J_2\)
after reduction on the integral groups. Their supports are
contained in \(U_r(F)F^\times\GL_r(\OO_F)\).
The original integral is the positive congruence volume.
In the dual integral the fixed column \(e_1\) forces the
central valuation to be zero, hence the determinant is a unit.
The two remaining additive coordinates are integral. They change
\(A(g)\) on the right by a unipotent in positions \(14,24\).
Both entries are invisible to the generic character, so integration
gives their full self-dual volume \(q\).
Consequently the canonical central actions
\[
 \pi_\Gamma(TI_4)=-\Gamma(T),\qquad
 \tau_\eta(TI_2)=-\eta(T)
\]
introduce no further factor. These support and quotient-volume
calculations apply equally in equal characteristic.

Put \(n(t)=\left(\begin{smallmatrix}1&t\\0&1\end{smallmatrix}\right)\).
For \(a,b\in k^\times\), put
\(g_{a,b}=\left(\begin{smallmatrix}0&a\\b&0\end{smallmatrix}\right)\).
The two Bruhat cells give
\begin{equation}
\label{eq:depth-zero-bruhat-coefficient}
 \gamma_{4,2}
 =\sum_{z\in k^\times}\theta_2(z)J_4(A(zI_2))
  +q\sum_{a,b\in k^\times}J_4(A(g_{a,b}))J_2(g_{a,b}).
\end{equation}
Indeed the upper-triangular representatives are diagonal, and
generic equivariance makes \(J_2(\diag(a,b))\)
zero unless \(a=b\). The open representatives are
\(g_{a,b}n(t)\), \(t\in k\). The two generic factors under
right multiplication by \(n(t)\) cancel, leaving the factor \(q\).

\proofstep{3}{The Green-character evaluations}\hypertarget{proofstep:1454785}{} 
For each \(x\in k_4^\times\), use the coefficients \(c_i,n\)
and the Kloosterman sum of
Definition~\ref{def:depth-zero-finite-sums}.
Green's cuspidal character formula \cite{Green55} vanishes unless the
characteristic polynomial is a power of one irreducible polynomial.
If that polynomial has degree \(d_f\), roots
\(x,x^q,\ldots,x^{q^{d_f-1}}\), and \(\nu_J\) primary Jordan blocks,
the value in rank four is
\[
 -\left(\sum_{j=0}^{d_f-1}\theta_4(x^{q^j})\right)
     \prod_{i=1}^{\nu_J-1}(1-q^{d_f i}).
\]
The companion matrices used here have eigenspace dimension at most
two. Thus the cyclic value is minus the root sum; the correction
for a second block is \(q\) times that sum when \(d_f=1\), and
\(q^2\) times that sum when \(d_f=2\).

Write an element of \(U_4\) as
\[
 \begin{pmatrix}n(\alpha)&Z_0\\0&n(\varphi)\end{pmatrix},
 \qquad
 Z_0=\begin{pmatrix}z_{11}&z_{12}\\z_{21}&z_{22}\end{pmatrix},
 \qquad s_0=\alpha+\varphi.
\]
Conjugating \(A(g)u\) gives the block companion matrix
\[
 M(h,V)=\begin{pmatrix}0&I_2\\h&V\end{pmatrix},
 \qquad h=gn(s_0),\qquad V=gZ_0.
\]
Its Bessel phase is \(\Psi(s_0+z_{21})\).
For each \(s_0\), there are \(q\) choices of
\((\alpha,\varphi)\); the coefficient is therefore \(q^{-5}\).

For \(g=zI_2\), its characteristic polynomial is
\[
 Z^4+z(z_{11}+z_{22})Z^3+z^2(z_{11}z_{22}+z_{12}z_{21})Z^2
       +z^2(z_{11}+z_{22}+z_{21}s_0)Z+z^2.
\]
Fix \(x\) with \(n=z^2\).
For \(z_{21}\ne0\), the coefficient equations leave \(q\) choices of
\(z_{11}\), and determine \(z_{22},z_{12},s_0\). Their additive sum is
\[
 q\operatorname{Kl}_k\!\left(c_1/n+c_3/z\right).
\]
For \(z_{21}=0\), the free \(s_0\)-sum is zero.
For a scalar eigenvalue \(x\), the noncyclic condition is
\(h+xV+x^2I_2=0\). Together with the characteristic polynomial,
it gives \(z=x^2\) and \(Z_0=(s_0/x)E_{12}\);
its correction again sums to zero.
For a quadratic primary polynomial \(Z^2+uZ+v\), two blocks
require \(h=vI_2,V=uI_2\). This gives one tuple with phase one
when \(z=v\), and its correction is \(q^{-3}\) times the root sum.
Consequently
\begin{equation}
\label{eq:depth-zero-scalar-bessel}
\begin{aligned}
 J_4(A(zI_2))
 ={}&-q^{-4}\sum_{\substack{x\in k_4^\times\\N_{k_4/k}(x)=z^2}}
       \theta_4(x)\operatorname{Kl}_k
          \!\left(c_1/n+c_3/z\right)\\
 &+q^{-3}\sum_{\substack{x\in k_2\setminus k\\
                        N_{k_2/k}(x)=z}}\theta_4(x).
\end{aligned}
\end{equation}

For \(g=g_{a,b}\), the characteristic coefficients are
\[
 c_3=az_{21}+bz_{12},\qquad c_2=ab(z_{12}z_{21}+z_{11}z_{22})+bs_0,\qquad
 c_1=ab(z_{11}+z_{22}+z_{21}s_0),\qquad n=ab.
\]
Eliminating \(z_{12},z_{22}\) gives
\[
 b(1+az_{11}z_{21})s_0
 =c_2+a c_3z_{21}+a^2z_{21}^2+abz_{11}^2+c_1z_{11}.
\]
If \(1+az_{11}z_{21}=0\), either there is no solution or the free
\(s_0\)-sum vanishes. For \(1+az_{11}z_{21}\ne0\), define
\[
 \mathcal R_{a,b}(x)=
 \sum_{\substack{z_{11},z_{21}\in k\\1+az_{11}z_{21}\ne0}}
 \Psi\!\left(
 z_{21}+\frac{c_2+a c_3z_{21}+a^2z_{21}^2+abz_{11}^2+c_1z_{11}}
              {b(1+az_{11}z_{21})}\right).
\]
A two-block irreducible quadratic primary class would require
\(h=vI_2\), impossible since \(h_{11}=0\) and \(v\ne0\).
For a scalar primary class, the equation
\(h+xV+x^2I_2=0\), together with the characteristic polynomial
\((Z-x)^4\), gives exactly
\[
 ab=x^4,\qquad s_0=0,\qquad
 z_{21}=x/a,\qquad z_{11}=z_{22}=x^{-1},\qquad z_{12}=x/b.
\]
In particular its phase is \(\Psi(x/a)\), rather than a free
\(s_0\)-sum. The Green correction is \(q\). Thus
\begin{equation}
\label{eq:depth-zero-open-bessel}
\begin{aligned}
 J_4(A(g_{a,b}))
 ={}&-q^{-5}\sum_{\substack{x\in k_4^\times\\N_{k_4/k}(x)=ab}}
          \theta_4(x)\mathcal R_{a,b}(x)\\
 &+q^{-4}\sum_{\substack{x\in k^\times\\x^4=ab}}
          \theta_4(x)\Psi(x/a).
\end{aligned}
\end{equation}
The matrix \(g_{a,b}n(t)\) is never scalar. The rank-two
Green formula, including its nonscalar repeated-root case, therefore gives
\[
 J_2(g_{a,b})
 =-q^{-1}\sum_{\substack{w\in k_2^\times\\N_{k_2/k}(w)=ab}}
       \theta_2(w)\Psi\!\left(
          \Tr_{k_2/k}(w)/b\right).
\]

\proofstep{4}{The finite identity and the two Gauss sums}\hypertarget{proofstep:1458918}{} 
Insert these evaluations into
\eqref{eq:depth-zero-bruhat-coefficient}.
In the cyclic open-cell term set \(r=a\), \(b=n/r\),
\(B=z_{11}\), and \(Y=rz_{21}\). The resulting sum is
\(\mathcal S(x,w)\) of Definition~\ref{def:depth-zero-finite-sums}.
The scalar-cell terms in \eqref{eq:depth-zero-scalar-bessel}
give the first and third terms of the correction below.
The noncyclic term in \eqref{eq:depth-zero-open-bessel} gives
\[
 -q\sum_{r\in k^\times}
       \Psi\!\left(x/r+\Tr_{k_2/k}(w)r/x^4\right)
 =-q\operatorname{Kl}_k\!\left(
          \Tr_{k_2/k}(w)/x^3\right).
\]
Thus, with \(\tau_w=\Tr_{k_2/k}(w)\),
\[
\begin{aligned}
 \mathcal B(x,w)={}&
 -q\,\mathbf1_{w\in k^\times}
       \operatorname{Kl}_k(c_1/n+c_3/w)\\
 &-q\,\mathbf1_{x\in k^\times}
       \operatorname{Kl}_k(\tau_w/x^3)\\
 &+q^2\,\mathbf1_{x\in k_2\setminus k,\,
                         w=N_{k_2/k}(x)},
\end{aligned}
\]
and
\[
 q^5\gamma_{4,2}
 =\sum_{\substack{x\in k_4^\times,\ w\in k_2^\times\\
                   N_{k_2/k}(w)=N_{k_4/k}(x)}}
     \theta_4(x)\theta_2(w)
        \bigl(\mathcal S(x,w)+\mathcal B(x,w)\bigr).
\]
Lemma~\ref{lem:depth-zero-finite-identity} replaces the bracket
by \(\mathcal T(x,w)\).

Expand the two Gauss sums in
\eqref{eq:depth-zero-arithmetic-factor}, with variables
\(U,V\in k_4^\times\), and set
\[
 x=(UV)^{-1},\qquad
 w=\{N_{k_4/k_2}(U)N_{k_4/k_2}(V)^q\}^{-1}.
\]
Then \(N_{k_2/k}(w)=n\), \(V=x^{-1}U^{-1}\), and
\[
 N_{k_4/k_2}(U)^{q-1}
       =w/N_{k_4/k_2}(x)^q.
\]
This is a bijection with the summation variables defining
\(\mathcal T(x,w)\). The multiplicative weight is
\(\theta_4(x)\theta_2(w)\), with no additional multiplicity.
The two Gauss sums therefore have product \(q^5\gamma_{4,2}\).
Multiplying the finite coefficient by \(q\) proves the equality
with \eqref{eq:depth-zero-arithmetic-factor}.

Finally, every nontrivial additive character of \(F\) is
\(\psi_F(a\,\cdot)\) for some \(a\in F^\times\).
On the Weil side its factor is
\[
 \det(\Sigma_\Gamma\otimes\Sigma_\eta)(a)
       |a|_F^{8(s-1/2)}
 =\det(\Sigma_\Gamma)(a)^2\det(\Sigma_\eta)(a)^4
       |a|_F^{8(s-1/2)}.
\]
The canonical central-character identities give the identical
factor on the automorphic side. At \(a=T\), the complete
character multiplier is \(\Gamma(T)^2\eta(T)^4\);
both rectifier signs disappear. This proves the assertion for
all additive characters and all inducing quasi-characters.
Replacing \(\Gamma,\eta\) by their inverses gives the dual assertion.
\end{proof}

\section{Ramified quadratic tests for an unramified quartic inducing field}\runningguide{Part \thepart\quad\S\thesection\qquad Ramified quadratic tests for an unramified quartic inducing field}
\label{sec:ramified-integral-quartic}

A scalar-minimal ramified quadratic test of Swan conductor \(2a-1\) has break \(a-1/2\), hence cannot equal an integral quartic break.  The cases are therefore the lower/adjacent range and the higher range.  If the quartic character has two positive levels, the higher range contains the mixed period treated separately below.

The weighted test vector, general lower-test analytic formula, and complete quadratic base-change label are established in Section~\ref{sec:shared-ramified-quadratic-tools}. The polynomial and integral-transport calculations in Section~\ref{rev-unr-section} are retained here with their setup and will also be used in the period-two comparisons.

\subsection{Ramified tests below the quartic break}

\subsubsection{Comparison with the Weil factor}

\begin{theorem}[Quadratic tests below an integral quartic break]
\label{thm:quartic-lower-ramified-quadratic}
Let \(L/F\) be unramified quartic, and let \(\Gamma\) be a
regular quasi-character of Swan conductor \(m>0\), whose
leading residue lies outside \(k\). Let \(\pi_\Gamma\) be
its canonical quartic representation and put
\(\Sigma_\Gamma=\Ind_{W_L}^{W_F}\Gamma\).
For every scalar-minimal quadratic supercuspidal representation
\(\tau\) of positive odd Swan conductor \(r_\tau<2m\),
\[
 \begin{aligned}
 L(s,\pi_\Gamma\times\tau)
   &=L(s,\Sigma_\Gamma\otimes\rec_{2,F}(\tau))=1,\\
 \eps_F(s,\pi_\Gamma\times\tau,\psi)
   &=\eps_F(s,\Sigma_\Gamma\otimes\rec_{2,F}(\tau),\psi)
 \end{aligned}
\]
for every \(s\) and every nontrivial additive character \(\psi\),
and likewise for the dual factors. Both tensor Swan conductors
are \(8m\). The same conclusions hold after twisting \(\tau\)
by any quasi-character of \(F^\times\) of Swan conductor at
most \(m\).
\end{theorem}
\begin{proof}
We use the fixed additive character \(\psi_F\), and put
\(\psi_L=\psi_F\circ\Tr_{L/F}\).
Write \(E_\tau\), \(\beta_\tau\), and \(\vartheta_\tau\)
for the minimal quadratic type data. Choose a cyclic ordinary coefficient \(H\in L\) of \(\Gamma\),
with \(v_L(H)=-m\). For a quadratic leading residue use the
successive norm characters in the proof of
Theorem~\ref{thm:odd-nonmatching-quadratic}. If the residual
character is tame, an integral digit outside the unramified
quadratic field supplies cyclicity without affecting the
ordinary law. Put
\[
 g_\tau(Z)=N_{E_\tau/F}(Z-\beta_\tau),\qquad
 f_H(Z)=N_{L/F}(Z-H).
\]
Proposition~\ref{prop:ramified-quadratic-analytic-factor} gives
the automorphic quotient
\begin{equation}
 \frac{\eps_F(s,\pi_\Gamma\times\tau,\psi_F)}
      {\eps_F(s,\pi_\Gamma,\psi_F)^2}
  =\frac{\Gamma(H)^2}
         {\Gamma(g_\tau(H))\vartheta_\tau(f_H(\beta_\tau))}.
 \label{eq:quartic-lower-ramified-factor}
\end{equation}
The quartic type's unramified rectifier contributes one:
\(v_L(g_\tau(H))=-2m\), and its value at \(H\) is squared.
Thus the formula uses the Weil label \(\Gamma\).

Let \(\rho_\tau=\rec_{2,F}(\tau)\). Apply
Theorem~\ref{thm:quadratic-unramified-unit-lift} and the
rank-two scalar Godement--Jacquet calculation over \(L\).
For odd \(m\), this is the calculation in the proof of
Theorem~\ref{thm:odd-nonmatching-quadratic}; for even \(m\),
it is \eqref{eq:even-nonmatching-27}. Both calculations hold
throughout \(2m>r_\tau\). Dividing by the square of the
rank-one factor gives
\[
 \frac{\eps_L(s,\rho_\tau|_{W_L}\otimes\Gamma,\psi_L)}
      {\eps_L(s,\Gamma,\psi_L)^2}
  =\frac{\Gamma(H)^2
               \psi_L(\Tr_{E_\tau L/L}\beta_\tau)}
         {\Gamma(g_\tau(H))\lambda_{\tau,L}(\beta_\tau+H)}.
\]
The complete squared middle Tate refinement cancels at even
\(m\), and the normalized hyperbolic sum is one at odd \(m\).
The inverse error from the minimal ordinary character has
hereditary grade \(2m-r_\tau\ge1\). Thus this uses the exact
rank-two calculation, including its boundary range.

Since \(v_{E_\tau L}(\beta_\tau+H)=-2m\), the unramified
factor in \eqref{eq:quadratic-unramified-type-label} is one
at that element. Its field value is
\[
 \lambda_{\tau,L}(\beta_\tau+H)
   =\vartheta_\tau\!\left(
          \prod_{i=0}^{3}(\beta_\tau+H^{\varphi_L^i})\right)
   =\vartheta_\tau(f_H(\beta_\tau)).
\]
Here \(\varphi_L\) generates \(\Gal(L/F)\).
The trace factor is also one: \(\Tr_{E_\tau L/L}\beta_\tau\)
belongs to \(F\), and its trace through the degree-four
extension is zero. The arithmetic quotient is therefore
exactly \eqref{eq:quartic-lower-ramified-factor}.

Tensor induction identifies the required Weil tensor with
\(\Ind_{W_L}^{W_F}(\Gamma\otimes\rho_\tau|_{W_L})\).
The induction constant has exponent two; the same is true
in the squared standard quartic factor. Both constants are
one. The established standard comparison for \(\pi_\Gamma\)
now proves the epsilon identity. The tensor has pure break
\(m\), rank eight, and Swan conductor \(8m\), so its Euler
factor is one. The automorphic Euler factor is one by the
unequal supercuspidal ranks. The determinant identities
give every additive character, and the dual data give the
dual factors.

Finally, let \(\chi\) be a quasi-character of \(F^\times\)
with \(\Sw(\chi)\le m\). Transfer its exact scalar twist
from \(\tau\) to \(\pi_\Gamma\), replacing \(\Gamma\) by
\(\Gamma(\chi\circ N_{L/F})\). Regularity is unchanged.
The depth remains \(m\), since any change in its leading
residue belongs to \(k\) and cannot cancel the original
residue outside \(k\). We apply the result just proved and
transfer the twist back on both sides. This retains the
entire tame and unramified values of \(\chi\).
\end{proof}

\subsection{Ramified tests at adjacent breaks}

\begin{theorem}\label{thm:adjacent-ramified-quadratic-test}
Let \(F=k((T))\) have characteristic two, let \(L/F\) be unramified of degree four, and let \(\Gamma\) have positive even Swan conductor \(m\), with leading residue of degree four over \(k\). Put \(\pi=\pi_\Gamma\) and \(\Sigma_\Gamma=\Ind_{W_L}^{W_F}\Gamma\). Let \(\tau\) be a scalar-minimal quadratic supercuspidal representation with \(r_\tau=\Sw(\tau)=2m+1\), and put \(\rho_\tau=\rec_{2,F}(\tau)\). Then
\begin{equation*}
\eps_F(s,\pi\times\tau,\psi)
   =\eps_F(s,\Sigma_\Gamma\otimes\rho_\tau,\psi)
\end{equation*}
for every spectral parameter and every nontrivial additive character. The assertion includes contragredients. Both Euler factors and both dual Euler factors are one, and the tensor Swan conductor is \(4r_\tau\).

\end{theorem}

\begin{definition}[The polynomial bases and test vectors]
\label{def:adjacent-polynomial-bases}
We use the data of Theorem~\ref{thm:adjacent-ramified-quadratic-test}
and the fixed residue character \(\psi_F\).
Let \(H\in L\) be an ordinary coefficient of \(\Gamma\),
put \(H_0=T^mH\), and write
\((E_\tau,\beta_\tau,\vartheta_\tau)\) for the minimal quadratic
character type. The field \(E_\tau\) is allowed to be inseparable;
\(\vartheta_\tau\) denotes its type character.
Set \(g_\tau(Z)=N_{E_\tau/F}(Z-\beta_\tau)\).
In each specified field basis, \(M_z\) denotes multiplication by \(z\).
We use the weighted vectors of Lemmas~\ref{lem:weighted-quartic-ordinary-vector}
and~\ref{lem:weighted-ramified-quadratic-vector}.

We apply the quartic lemma at target level \(m_\eta=a\), and the quadratic lemma at additive-character level \(a\). Write \(\OO=\OO_F\). Put \(m=2h\), \(a=2h+1\), \(A=T^aH\), \(X=T^a\beta_\tau\), and \(\psi_a(x)=\psi_F(T^{-a}x)\). Write \(g_X(Z)=Z^2+p_XZ+n_X\), \(\Phi_A(Z)=N_{L/F}(Z-A)\), \(\rho^\circ=T^{-1}g_X(A)\), and \(B=B_\Phi^\circ=T^{-2}\Phi_A(X)\). Both \(\rho^\circ\) and \(B\) are field units. The quartic scalar label is \(\Xi_\pi=\unr_L(-1)\Gamma\). Set
\begin{equation*}
P_0(g)=\begin{pmatrix}0&I_2\\g&0\end{pmatrix},\qquad
 n_+(D)=\begin{pmatrix}I_2&D\\0&I_2\end{pmatrix},\qquad \mathbf r_2=(0,1).
\end{equation*}
Put \(G=M_X\) in the basis \((1,X)\). Take \(W_\tau\) with the opposite quadratic generic character.
The vector \(W^\circ\) is expressed in the basis \((1,A,\rho/T,A\rho/T)\), where \(\rho=g_X(A)\). The quartic generic character is \(\psi_{4,a}^\circ(n)=\psi_a(n_{12}+Tn_{23}+n_{34})\). Fix the same quotient measure in the original and dual integrals, and self-dual column measure for \(\psi_a\). Put
\begin{equation*}
J_s(W^\circ,W_\tau)=\int_{N_2\backslash\GL_2(F)}\int_{F^2}W^\circ(P_0(g)n_+(\mathbf c\mathbf r_2))W_\tau(g)|\det g|^s\,d\mathbf c\,d\dot g,
\end{equation*}
and
\begin{equation*}
C_0=\vol\bigl((N_2\cap \mathsf K_{h+1}^{(2)})\backslash \mathsf K_{h+1}^{(2)}\bigr).
\end{equation*}

The polynomial division coefficients are defined by
\[
 \Phi_A=g_X^2+(\kappa_0+\kappa_1Z)g_X+\mu_0+\mu_1Z.
\]
\end{definition}

\begin{lemma}[The column integral]\label{lem:adjacent-ramified-column}
For every \(g\in\GL_2(F)\) and \(\mathbf c\in F^2\),
\begin{equation}
W^\circ(P_0(g)n_+(\mathbf c\mathbf r_2))
 =1_{T^h\OO^2}(\mathbf c)\,W^\circ(P_0(g)).                 \label{eq:adjacent-ramified-1}
\end{equation}
Consequently, with the quotient and self-dual column measures of Definition~\ref{def:adjacent-polynomial-bases},
\begin{equation}
J_s(W^\circ,W_\tau)
 =q^2\int_{N_2\backslash\GL_2(F)}
 W^\circ(P_0(g))W_\tau(g)|\det g|^s\,d\dot g.                 \label{eq:adjacent-ramified-2}
\end{equation}
\end{lemma}
\begin{proof}
Multiplication by \(A\) is exactly
\begin{equation}
A^\circ=
 \begin{pmatrix}
 0&n_X&0&\mu_0/T\\
 1&p_X&0&\mu_1/T\\
 0&T&0&\kappa_0+n_X\\
 0&0&1&\kappa_1+p_X
 \end{pmatrix}.                                                \label{eq:adjacent-ramified-3}
\end{equation}
Indeed \(A^2=\rho+p_XA+n_X\), and
\(A^2\rho=(\kappa_0+n_X)\rho+(\kappa_1+p_X)A\rho+\mu_0+\mu_1A\).
In two-by-two blocks, in particular,
\begin{equation}
A^\circ_{12}=T M_{B_\Phi^\circ}e_1\mathbf r_2,
 \qquad A^\circ_{21}=T E_{12}.                                 \label{eq:adjacent-ramified-4}
\end{equation}

The transported ordinary group is
\begin{equation*}
H^\circ=1+
 \begin{pmatrix}
 T^{h+1}M_2(\OO)&T^hM_2(\OO)\\
 T^{h+2}M_2(\OO)&T^{h+1}M_2(\OO)
 \end{pmatrix}.
\end{equation*}
On it the right character is
\(\theta({\varkappa})=\psi_a(\tr(A^\circ({\varkappa}-I)))\).
This follows by conjugating the original ordinary group by
\(S_{\rm bas}=\diag(I_2,TI_2)\).

Put \(D=\mathbf c\mathbf r_2\) and take
\begin{equation*}
L=\begin{pmatrix}l_1&l_2\\0&0\end{pmatrix},\qquad
 l_1,l_2\in T^{h+2}\OO,
 \qquad {\varkappa}_L=\begin{pmatrix}I&0\\L&I\end{pmatrix}\in H^\circ.
\end{equation*}
Since \(\mathbf r_2L=0\), one has \(DL=0\), and exact multiplication gives
\begin{equation*}
(P_0(g)n_+(D)){\varkappa}_L(P_0(g)n_+(D))^{-1}
 =\begin{pmatrix}I+LD&Lg^{-1}\\0&I\end{pmatrix}\in N_4.
\end{equation*}
Its weighted generic value is \(\psi_a(l_1c_1+l_2c_2)\):
the only possible additional simple-root entry is
\((Lg^{-1})_{21}=0\). The right ordinary value is one, since
\begin{equation*}
\tr(A^\circ_{12}L)
 =T\mathbf r_2L M_{B_\Phi^\circ}e_1=0.
\end{equation*}
Therefore a nonzero Whittaker value forces
\(\psi_a(l_1c_1+l_2c_2)=1\) for every such \(l_1,l_2\).
The annihilator of \(T^{h+2}\OO\) for \(\psi_a\) is
\(T^{a+1-(h+2)}\OO=T^h\OO\), proving the asserted support.

For \(\mathbf c\in T^h\OO^2\), the matrix \(n_+(\mathbf c\mathbf r_2)\) belongs to \(H^\circ\), and its right character is one because
\begin{equation*}
\tr(A^\circ_{21}\mathbf c\mathbf r_2)
 =T\mathbf r_2E_{12}\mathbf c=0.
\end{equation*}
This proves \eqref{eq:adjacent-ramified-1}. The conductor ideal of \(\psi_a\) is
\(T^{a+1}\OO\), so its self-dual measure has
\(\vol(\OO)=q^{(a+1)/2}=q^{h+1}\).
Thus \(\vol(T^h\OO^2)=q^2\), proving \eqref{eq:adjacent-ramified-2}.
No change of quotient measure occurs. 
\end{proof}
\subsubsection{Unit support and the field-unit quotient}

\begin{lemma}[Unit support and the field-unit quotient]\label{lem:adjacent-ramified-field-quotient}
Assume \(h\ge1\). Put
\begin{equation*}
\mathcal U=\begin{cases}
 (1+T^{h-1}\OO_{E_\tau})/(1+T^{h+1}\OO_{E_\tau}),&h\ge2,\\
 \OO_{E_\tau}^\times/(1+T^2\OO_{E_\tau}),&h=1.
\end{cases}
\end{equation*}
Its cardinality is \(q^4\) for \(h\ge2\) and \((q-1)q^3\) for \(h=1\). With any representatives in its numerator,
\begin{equation}
J_s(W^\circ,W_\tau)=
 q^2 C_0\vartheta_\tau(B_\Phi^\circ)^{-1}
 \sum_{u\in\mathcal U}\vartheta_\tau(u)
       W^\circ\!\left(P_0(M_{(B_\Phi^\circ)^{-1}u})\right).    \label{eq:adjacent-ramified-15}
\end{equation}
Every nonzero integrand in \eqref{eq:adjacent-ramified-2} has unit determinant. Formula \eqref{eq:adjacent-ramified-15} has no dependence on \(s\), and retains the exact quotient and column measures.
\end{lemma}
\begin{proof}
\proofstep{1}{The original type vector and the four-digit projector}\hypertarget{proofstep:1473915}{} 

We use the integral basis \((1,H_0,H_0^2,H_0^3)\) of \(\OO_L\), and use its multiplication matrix \(M_{H_0}\). Its reduction has irreducible degree-four characteristic polynomial. In this paragraph all matrix groups are expressed in this original integral basis. The canonical positive-depth toral type has group \(L^\times \mathsf K_h^{(4)}\). Let \(W_0\) be its type Whittaker coefficient, normalized by \(W_0(1)=1\), with support contained in
\begin{equation*}
N_4L^\times \mathsf K_h^{(4)}.
\end{equation*}
It has ordinary character \({\varkappa}\mapsto\psi_F(T^{-2h}\tr({M_{H_0}}({\varkappa}-I)))\) on \(\mathsf K_{h+1}^{(4)}\), and both its vector and functional have the prescribed generic character on \(N_4\cap \mathsf K_h^{(4)}\). These are the generic vector and functional in the toral Heisenberg type. No lower middle action is being set equal to one.

The multiplication matrix of the field unit \(\rho^\circ\), in this integral basis, is
\begin{equation}
M_{\rho^\circ}=nI+T({M_{H_0}}^2+p{M_{H_0}}),\qquad n=n_X/T\in\OO^\times,
 \quad p=p_X/T\in\OO.                                  \label{eq:adjacent-ramified-17}
\end{equation}
Its residue is scalar. To compute the action on the Heisenberg representation, take \(g=1+T^hY\). Write \(\delta Y=M_{\rho^\circ}YM_{\rho^\circ}^{-1}-Y\in TM_4(\OO)\). In the group commutator the linear trace term vanishes exactly, because \([M_{\rho^\circ},{M_{H_0}}]=0\) gives \(\tr({M_{H_0}}\delta Y)=0\). The quadratic term \(T^{2h}\delta Y\,Y\) has depth at least \(2h+1\), as do all subsequent relevant terms. Hence
\begin{equation*}
\tr\bigl({M_{H_0}}(M_{\rho^\circ}gM_{\rho^\circ}^{-1}g^{-1}-I)\bigr)
                         \in T^{2h+1}\OO.
\end{equation*}
Thus \(M_{\rho^\circ}\) commutes with the irreducible Heisenberg action, including its ordinary phases; no affine character remains. Schur's lemma makes its action scalar, and the field quasi-character fixes that scalar as \(\Xi_\pi(\rho^\circ)\). The scalar residue has the same prescribed central value. In particular
\begin{equation*}
W_0(gM_{\rho^\circ}^{-1})=\Xi_\pi(\rho^\circ)^{-1}W_0(g).
\end{equation*}

The weighted ordinary projector defining \(W^\circ\), expressed in this original integral basis, is exactly the probability projector
\begin{equation*}
P_Uv_0=q^{-4}\sum_{x,y,z_0,z_1\in k}\pi(U(x,y,z_0,z_1))v_0,
\end{equation*}
where constant residue lifts are used and
\begin{equation}
U(x,y,z_0,z_1)
 =I+T^{h-1}(xE_{13}+yE_{24}+z_1E_{14})+T^{h-2}z_0E_{14}.       \label{eq:adjacent-ramified-18}
\end{equation}
To see the exact probability, first use the power basis of \(A=TH_0\). Conjugating its upper ordinary subgroup at depth \(h+1\) by \(\diag(1,T,T^2,T^3)\) gives simple-root depths \(h\), next-root depths \(h-1\), and highest-root depth \(h-2\). The simple roots and all deeper digits already act by their generic characters on \(v_0\). The four remaining digits are precisely \eqref{eq:adjacent-ramified-18}, and their characters are one. They form an abelian group of representatives. The lower Gaussian factors are ordinary on \(v_0\), so the ordinary probability projector reduces to this upper average. More precisely, write \(D=\diag(1,T,T^2,T^3)\), let \(Q\)
have columns \(1,Z,g_X(Z),Zg_X(Z)\) in ascending powers,
and put \(S=\diag(1,1,T^{-1},T^{-1})\).
Only \(Q\) is used to regroup the powers before projection.
It is upper unitriangular over \(\OO\), its two possibly nonzero
simple-root entries agree, and conjugation by it preserves
the congruence group and transports its trace character.
Then \(S\) transports that group to \(H^\circ\), with
probability measure still of mass one. Thus for
\(\mathsf C=DQS\) the projected value at \(g\) is
\[
 q^{-4}\sum_{x,y,z_0,z_1\in k}
 W_0\bigl(\mathsf C g\mathsf C^{-1}U(x,y,z_0,z_1)\bigr).
\]

The change from the original integral basis to \((1,A,\rho^\circ,A\rho^\circ)\) is the upper triangular matrix
\begin{equation*}
{\mathsf C}=\begin{pmatrix}
 1&0&n&0\\
 0&T&Tp&Tn\\
 0&0&T&T^2p\\
 0&0&0&T^2
 \end{pmatrix}.
\end{equation*}
Its diagonal gives the weighted generic character \(\psi_{4,a}^\circ\) of Definition~\ref{def:adjacent-polynomial-bases}.

Put
\begin{equation*}
P={\mathsf C}\diag(I_2,0){\mathsf C}^{-1},\qquad
 V={\mathsf C}\diag(G,0){\mathsf C}^{-1}.
\end{equation*}
Write \(R=M_{\rho^\circ}\) in two-by-two blocks, and put
\[
 C=\begin{pmatrix}1&p\\0&1\end{pmatrix},\qquad
 A_*=R_{21}^{-1}R_{22},\qquad D_*=R_{11}A_*+R_{12}.
\]
Here \(R_{21}=TC\), \(C^{-1}=C\), and
\(R\binom{A_*}{I}=\binom{D_*}{0}\), so \(D_*\) is invertible.
The first two columns of \(R\) span the last plane of \(\mathsf C\).
Thus with \(X_*=D_*^{-1}
\left(\begin{smallmatrix}0&n\\ T&Tp\end{smallmatrix}\right)D_*\),
\begin{equation}\label{eq:adjacent-ramified-20}
 R^{-1}PR=\begin{pmatrix}0&A_*\\0&I\end{pmatrix},
 \qquad R^{-1}VR=\begin{pmatrix}0&A_*X_*\\0&X_*\end{pmatrix}.
\end{equation}
In particular, if \(U=I+
\left(\begin{smallmatrix}0&Z'\\0&0\end{smallmatrix}\right)\)
and \(W=TD_*^{-1}Z'C\), then
\[
 R^{-1}UR=I+\binom{A_*}{I}W(I,A_*).
\]

Write \(n_0=\bar n\), \(p_0=\bar p\), and let \(c\) be the cubic
coefficient of the characteristic polynomial of \(\bar M_{H_0}\).
From \eqref{eq:adjacent-ramified-17},
\[
 \begin{aligned}
 A_*&=nT^{-1}C+O(1), & (A_*)_{21}&\equiv c+p_0\pmod T,\\
 D_*&=n^2T^{-1}C+O(1), & (D_*)_{21}&\equiv n_0c\pmod T .
 \end{aligned}
\]
Indeed the two diagonal blocks of \(M_{H_0}^2+pM_{H_0}\)
have \(21\) entries \(p,c+p_0\) modulo \(T\). Hence
\(D_*^{-1}=Tn^{-2}C+O(T^2)\), with \(21\) entry
\(T^2c/n_0^3+O(T^3)\), and \(X_*\equiv n_0E_{12}\pmod T\).
Let \(\operatorname{low}\) retain the diagonal and lower entries.
The two block formulas give
\begin{equation}
\begin{aligned}
 \operatorname{low}(M_{\rho^\circ}^{-1}PM_{\rho^\circ})&=E_{33}+E_{44}+O(T),\\
 \operatorname{low}(M_{\rho^\circ}^{-1}VM_{\rho^\circ})&=T L_X+O(T^2),\\
 L_X&=E_{43}+(c+p_0)E_{33}+cE_{44},\\
 \operatorname{low}(M_{\rho^\circ}^{-1}E_{13}M_{\rho^\circ})
   &=Tn_0^{-1}(E_{11}+E_{33})+O(T^2),\\
 \operatorname{low}(M_{\rho^\circ}^{-1}E_{24}M_{\rho^\circ})
   &=Tn_0^{-1}(E_{22}+E_{44})+O(T^2),\\
 \operatorname{low}(M_{\rho^\circ}^{-1}E_{14}M_{\rho^\circ})
   &=T^2n_0^{-2}L_{14}+O(T^3),\\
 L_{14}&=p_0E_{22}+E_{32}+(c+p_0)E_{33}+cE_{44}.
 \end{aligned}                                                 \label{eq:adjacent-ramified-21}
\end{equation}
For example for \(E_{14}\) the block \(Z'\) is \(E_{12}\).
The first column of \(W\) is zero and its second has entries
\(T^2/n_0^2+O(T^3)\), \(T^3c/n_0^3+O(T^4)\).
The two diagonal blocks \(A_*W,WA_*\) then give exactly the
diagonal of \(L_{14}\).

For any \(u\in E_\tau^\times\), set \(D_u={\mathsf C}\diag(M_u,I_2){\mathsf C}^{-1}\). The polynomial division in Definition~\ref{def:adjacent-polynomial-bases} gives the upper unipotent normalizer
\[
 \begin{aligned}
 V_0&=I_2+\kappa_1E_{12},\\
 \mathsf J&=\begin{pmatrix}
  \kappa_0&\kappa_1\kappa_0+\kappa_1n_X+\mu_1\\
  \kappa_1&\kappa_0+\kappa_1p_X+\kappa_1^2
 \end{pmatrix},\\
 N^\circ&=\begin{pmatrix}I_2&T^{-1}\mathsf J\\0&V_0\end{pmatrix}
       =P_0(M_{B^{-1}})M_{\rho^\circ}.
 \end{aligned}
\]
Its generic value is
\(\psi_{4,a}^\circ(N^\circ)=\psi_a(\kappa_1+\kappa_1)=1\).
In this identity \(M_{\rho^\circ}=\mathsf C^{-1}R\mathsf C\)
is in the grouped basis. Since
\(P_0(M_{B^{-1}u})=N^\circ M_{\rho^\circ}^{-1}\diag(M_u,I_2)\),
remove the left unipotent and insert \(R\) on the far right
of each raw coefficient, after \(U\). Its scalar on the
original vector gives
\begin{equation}
\begin{aligned}
 &W^\circ(P_0(M_{B^{-1}u}))\\
 &\quad=\Xi_\pi(\rho^\circ)^{-1}q^{-4}
   \sum_{x,y,z_0,z_1\in k}
 W_0\left(M_{\rho^\circ}^{-1}D_uU(x,y,z_0,z_1)M_{\rho^\circ}\right),
 \end{aligned}                                                 \label{eq:adjacent-ramified-22}
\end{equation}
where \(B=B_\Phi^\circ\).

To determine the support, set \(D=0\) in the preceding lower-block
calculation and take any \(L\in T^{h+2}M_2(\OO)\). Conjugation
by \(P_0(g)\) gives \(n_+(Lg^{-1})\). If \(W^\circ(P_0(g))\ne0\),
comparison of its weighted generic character with
\eqref{eq:adjacent-ramified-4} via the trace pairing gives
\begin{equation}
 g^{-1}e_1\equiv M_Be_1\pmod{T^{h-1}\OO^2}.\label{eq:adjacent-ramified-7}
\end{equation}
At this boundary the original quadratic character-type vector already has the required ordinary and upper generic laws, because \(\mathsf K_{h+1}^{(2)}\subset1+\frP_\tau^{2h+1}\). Its support is therefore exactly \(N_2E_\tau^\times(1+\frP_\tau^{2h+1})\), with its type character.
 Write \(K=\mathsf K_{h+1}^{(2)}\). Since
\begin{equation*}
\frP_\tau^{2h+1}=
 \begin{pmatrix}T^{h+1}\OO&T^{h+1}\OO\\
                 T^h\OO&T^{h+1}\OO\end{pmatrix},
\end{equation*}
its only additional matrix digit beyond \(T^{h+1}M_2(\OO)\) is the lower-left digit. For \(z\in\OO\), the field unit \(1+T^hzX\) has multiplication matrix
\begin{equation*}
I+T^hz\begin{pmatrix}0&n_X\\1&p_X\end{pmatrix}
 \equiv I+T^hzE_{21}\pmod{T^{h+1}M_2(\OO)}.
\end{equation*}
It follows by multiplying by its integral inverse that
\begin{equation*}
E_\tau^\times(1+\frP_\tau^{2h+1})=E_\tau^\times K.
\end{equation*}
Thus every point of the quadratic Whittaker support has the form \(ne u\), with \(n\in N_2\), \(e\in E_\tau^\times\), and \(u\in K\).

The product
\begin{equation*}
F(g)=W^\circ(P_0(g))W_\tau(g)
\end{equation*}
is left \(N_2\)-invariant and right \(K\)-invariant. Indeed
\(P_0(ng)=\diag(I_2,n)P_0(g)\), so left generic characters cancel. Also
\(P_0(gu)=P_0(g)\diag(u,I_2)\), and the top-left block of \eqref{eq:adjacent-ramified-3} is exactly \(G\), so the two complete ordinary characters cancel.

Suppose first that \(h\ge2\). If \(F(ne k)\ne0\), then \(F(e)\ne0\), and \eqref{eq:adjacent-ramified-7} gives
\begin{equation*}
e^{-1}\equiv B_\Phi^\circ\pmod{T^{h-1}\OO_{E_\tau}},
\end{equation*}
using the integral basis \((1,X)\). Since \(h-1\ge1\) and \(B_\Phi^\circ\) is a field unit, \(e\) is a field unit. Thus \(|\det(ne k)|=1\).

Every such \(e\) can be written \(e=(B_\Phi^\circ)^{-1}u\) with \(u\in1+T^{h-1}\OO_{E_\tau}\). Field units normalize \(K\), and
\begin{equation*}
E_\tau^\times\cap N_2K=1+T^{h+1}\OO_{E_\tau}.
\end{equation*}
For the second equality, a field multiplication matrix
\(\left(\begin{smallmatrix}s&n_Xt\\t&s+p_Xt\end{smallmatrix}\right)\)
which is upper unipotent modulo \(T^{h+1}\) has \(t\equiv0\) and \(s\equiv1\) modulo that power. Conversely these conditions put it in \(K\).
Consequently the possible quotient cosets are exactly the \(q^4\) distinct sets
\(N_2M_{(B_\Phi^\circ)^{-1}u}K\), indexed by \(\mathcal U\). Here “possible” allows that the quartic coefficient vanishes on some of them.

Each such quotient coset has volume \(C_0\): the field unit normalizes \(K\), so the coset is a right translate of \(N_2K\), and the fixed quotient measure is right invariant. Its integrand is
\(W^\circ(P_0(M_{(B_\Phi^\circ)^{-1}u}))\vartheta_\tau((B_\Phi^\circ)^{-1}u)\).
Substitute these facts in \eqref{eq:adjacent-ramified-2} to obtain \eqref{eq:adjacent-ramified-15}. 
Now let \(h=1\). The column calculation contributes \(q^2\). The quadratic character type still satisfies \(J_\tau=E_\tau^\times \mathsf K_2^{(2)}\), and the integrand is constant on left \(N_2\), right \(\mathsf K_2^{(2)}\) cosets. The congruence \eqref{eq:adjacent-ramified-7} says
\begin{equation*}
e^{-1}\in\OO_{E_\tau}
\end{equation*}
on a possible field representative \(e\), so \(v_{E_\tau}(e)\le0\).

For an original field representative, replace it by its product with the fixed field unit \(B\); this preserves its valuation and the integrality of its inverse. Denote this product by \(e\). We use the original toral-type Whittaker coefficient and the four-digit projector with representative
\begin{equation*}
U=I+xE_{13}+yE_{24}+z_1E_{14}+T^{-1}z_0E_{14}.
\end{equation*}

After the fixed field-unit and neutral-upper transformations, its original-basis matrix is
\begin{equation*}
Z=M_{\rho^\circ}^{-1}D_eUM_{\rho^\circ},\qquad D_e={\mathsf C}\diag(M_e,I_2){\mathsf C}^{-1}.
\end{equation*}
Its determinant valuation is \(v_E(e)\). The type support \(N_4L^\times \mathsf K_1^{(4)}\) requires this valuation to be divisible by four. Thus a negative value can only be \(v_E(e)=-4j\), \(j\ge1\). Write
\begin{equation*}
e=s+tX,\qquad v_F(s)=-2j,\qquad v_F(t)\ge-2j.
\end{equation*}
Here \(D_e=I+(s-1)P+tV\). More generally for any \(e=s+tX\)
and the projector \(U\) in \eqref{eq:adjacent-ramified-18}, put
\[
 R_e=sI+tX_*,\qquad L_e=R_e W,\qquad Y_e=R_e(I+WA_*).
\]
By the block formulas above,
\begin{equation}\label{eq:adjacent-smallest-1}
 R^{-1}D_eUR=
 \begin{pmatrix}I+A_*L_e&A_*(Y_e-I)\\ L_e&Y_e\end{pmatrix}.
\end{equation}
At \(h=1\) the only possible pole of \(Z'\) is \(T^{-1}z_0E_{12}\).
Thus \(W\equiv Tz_0n_0^{-2}E_{12}\pmod{T^2}\) and
\(I+WA_*\equiv I+z_0n_0^{-1}E_{12}\pmod T\).
It follows that \(Z_{44}=(Y_e)_{22}\equiv s\bmod T^{-2j+1}\),
so \(v_F(Z_{44})=-2j\).

On the other hand, if \(W_0(Z)\ne0\), write \(Z=n_4l{\varkappa}\) with \(l\in L^\times\), \({\varkappa}\in \mathsf K_1^{(4)}\). Its determinant forces \(v_L(l)=-j\). Since left upper unipotents leave the bottom row unchanged, every entry of that row has valuation at least \(-j\). This contradicts \eqref{eq:adjacent-smallest-1}. Therefore negative determinant valuation is impossible, and every nonzero integrand has \(e\in\OO_E^\times\).

The possible cosets are therefore \(N_2M_{B^{-1}u}\mathsf K_2^{(2)}\), indexed by \(u\in\OO_E^\times/(1+T^2\OO_E)\). There are \((q-1)q^3\) such cosets. Their stabilizer intersections are conjugate by right translation by \(M_{B^{-1}u}\), so each has quotient volume \(C_0\). This proves \eqref{eq:adjacent-ramified-15} also when \(h=1\).

\end{proof}
\subsubsection{The coefficient at adjacent breaks}

\begin{lemma}[The finite adjacent coefficient]\label{lem:adjacent-ramified-finite-coefficient}
Suppose that \(\overline{T^mH}\) has degree four over \(k\), and let \(h\ge1\). For the quartic Whittaker vector and the quadratic field character,
\begin{equation}
\sum_{u\in\mathcal U}\vartheta_\tau(u)
    W^\circ\bigl(P_0(M_{B^{-1}u})\bigr)
       =q^{-2}\Xi_\pi(\rho^\circ)^{-1}.\label{eq:adjacent-ramified-16}
\end{equation}

\end{lemma}
\begin{proof}
We use the toral coefficient \(W_0\) and its four-digit probability
projector from the proof of
Lemma~\ref{lem:adjacent-ramified-field-quotient}.

\proofstep{1}{The field and projector digits}\hypertarget{proofstep:1487615}{}
For every \(h\ge1\) write \(u=s+tX\), where
\[
 s=1+T^{h-1}s_0+T^h s_1,\qquad
 t=T^{h-1}t_0+T^h t_1,\qquad s_i,t_i\in k .
\]
At \(h=1\) require \(1+s_0\ne0\).
Use \(A_*,D_*,X_*,R_u,L_u,Y_u\) of the preceding lemma.
Then
\begin{equation}\label{eq:adjacent-ramified-23}
 Z'=T^{h-1}\begin{pmatrix}x&z_1+T^{-1}z_0\\0&y\end{pmatrix},
 \qquad W=TD_*^{-1}Z'C .
\end{equation}
We shall prove that a nonzero summand requires
\begin{equation}\label{eq:adjacent-ramified-24}
 s_0=t_0=s_1=z_0=0,\qquad x=y .
\end{equation}
Since \((D_*^{-1})_{21}\in T^2\OO\),
\begin{equation}\label{eq:adjacent-ramified-29}
 W\in
 \begin{pmatrix}
  T^{h+1}\OO&T^h\OO\\ T^{h+2}\OO&T^{h+1}\OO
 \end{pmatrix},\qquad
 W_{12}\equiv T^h z_0/n_0^2\pmod{T^{h+1}}.
\end{equation}
Both \(A_*W\) and \(WA_*\) have entries in
\(\left(\begin{smallmatrix}T^h\OO&T^{h-1}\OO\\
 T^{h+1}\OO&T^h\OO\end{smallmatrix}\right)\).
In particular \(I+WA_*\) is invertible over \(\OO\), as is
\(Y_u\).

\proofstep{2}{Exact upper elimination}\hypertarget{proofstep:1490018}{}
In \eqref{eq:adjacent-smallest-1} subtract the bottom block row
multiplied by \(A_*(Y_u-I)Y_u^{-1}\) from the top one.
This changes the Whittaker coefficient only by a nonzero factor.
The result is
\begin{equation}\label{eq:adjacent-ramified-30}
 \begin{pmatrix}
 (I+A_*W)^{-1}&0\\ L_u&Y_u
 \end{pmatrix}.
\end{equation}
Indeed \(Y_u^{-1}L_u=(I+WA_*)^{-1}W\). Thus the top
diagonal block is independent of the field digits, even for
\(h=1\) when the eliminated block can have a pole.

\proofstep{3}{The first diagonal digit}\hypertarget{proofstep:1493071}{}
The two diagonal blocks are upper triangular modulo \(T^h\),
with diagonal residues \(1,1\) and \(s,s\) modulo \(T^h\).
Also \(L_u\in T^h M_2(\OO)\). After upper elimination within
the blocks the reduction modulo \(T^h\) is therefore
\begin{equation}\label{eq:adjacent-smallest-3}
 \diag(1,1,s,s).
\end{equation}
On the support \(N_4 L^\times\mathsf K_h^{(4)}\) an integral
matrix of unit determinant with this reduction must have scalar
reduction modulo \(T^h\). In fact the field multiplier is a unit,
so the left unipotent is integral. The field multiplier is then
upper triangular modulo \(T^h\) and its first column forces it
to be scalar there. Hence \(s_0=0\).

\proofstep{4}{The two lower entries}\hypertarget{proofstep:1493398}{}
Now the matrix after upper elimination is \(I+T^hY\) modulo
\(T^{h+1}\). The only possible strict lower entries of \(Y\)
are
\[
 Y_{32}=z_0/n_0^2,\qquad Y_{43}=t_0.
\]
Indeed the bottom row of \(L_u\) vanishes modulo \(T^{h+1}\),
and \((Y_u)_{21}\equiv T^h t_0\pmod{T^{h+1}}\)
since \((X_*)_{21}\equiv T\pmod{T^2}\).
Thus even upper elimination by a unit at \(h=1\) does not
alter these two entries.

\proofstep{5}{The middle commutator}\hypertarget{proofstep:1494730}{}
On the support, commuting with every upper unipotent at depth
\(h\) and using genericity on both sides gives
\(\tr([\bar M_{H_0},Y]N)=0\) for every strictly upper
residue matrix \(N\). Indeed the commutator lies at ordinary
depth \(2h\) and its character is exactly the residue pairing.
The entries \(31,42\) of the bracket are
\(Y_{32},Y_{32}+Y_{43}\), forcing \(z_0=t_0=0\).
The three simple subdiagonal equations now give equal diagonal
entries of \(Y\).

\proofstep{6}{The remaining diagonal digits}\hypertarget{proofstep:1495721}{}
With \(z_0=t_0=0\), the diagonal blocks in
\eqref{eq:adjacent-ramified-30} are both identity modulo \(T^h\).
The leading terms of \(A_*W\) and \(WA_*\) are
\(T^h n^{-1}\left(\begin{smallmatrix}x&z_1\\0&y\end{smallmatrix}\right)C\)
and \(T^h n^{-1}C\left(\begin{smallmatrix}x&z_1\\0&y\end{smallmatrix}\right)\)
modulo \(T^{h+1}\), respectively. Thus the four diagonal
entries of \(Y\) are \(x/n_0,y/n_0,s_1+x/n_0,s_1+y/n_0\).
Their equality gives \(s_1=0\) and \(x=y\), completing the
proof of \eqref{eq:adjacent-ramified-24}.

\proofstep{7}{Cancellation of the retained scalar radical}\hypertarget{proofstep:1496511}{} 

The support elimination has now been proved for every \(h\ge1\). For the surviving terms put
\begin{equation*}
\begin{aligned}
 u_t&=1+T^htX,\\
 \Delta_t&=M_{\rho^\circ}^{-1}{\mathsf C}\diag(M_{u_t},I_2){\mathsf C}^{-1}M_{\rho^\circ},\\
 Z_{x,z}&=M_{\rho^\circ}^{-1}
  \bigl(I+T^{h-1}(xE_{13}+xE_{24}+zE_{14})\bigr)M_{\rho^\circ}.
 \end{aligned}
\end{equation*}
By \eqref{eq:adjacent-ramified-21}, \(\Delta_t\in N_4\mathsf K_{h+1}^{(4)}\). In its Gaussian factorization \(\Delta_t=n_t{\varkappa}_t\), with \({\varkappa}_t\) lower triangular, the relevant leading terms are
\begin{equation}
n_t-I=T^{h-1}n_0^2tE_{14}+O(T^h),\qquad
 {\varkappa}_t-I=T^{h+1}tL_X+O(T^{h+2}).                                 \label{eq:adjacent-ramified-25}
\end{equation}
The quadratic correction to the sum of the upper generic phase and the lower ordinary phase is zero, because
\(\tr(\bar {M_{H_0}} E_{14}L_X)=0\). All subsequent terms have depth at least \(2h+1\). Consequently the phase is the trace of \(\Delta_t-I\). Since \(M_{\rho^\circ}\) commutes with \({M_{H_0}}\), \eqref{eq:adjacent-ramified-3} gives
\begin{equation*}
W_0(\Delta_t)
  =\psi_F(T^{-2h}\tr({M_{H_0}}(\Delta_t-I)))
  =\vartheta_\tau(u_t)^{-1}.
\end{equation*}
The last equality is the quadratic character-type law, since \(u_t\in1+\frP_\tau^{2h+1}\). In characteristic two the additive character and its inverse coincide. No truncation of \(\vartheta_\tau\) has been made.

The middle lower residue of \(Z_{x,z}\) is the scalar \((x/n_0)I_4\). Thus it has a factorization
\begin{equation*}
Z_{x,z}=n_{x,z}\,c_x {\varkappa}_{x,z},\qquad
 c_x\in F^\times,\quad {\varkappa}_{x,z}\in \mathsf K_{h+1}^{(4)},
\end{equation*}
where \(c_x\equiv1+T^hx/n_0\pmod{T^{h+1}}\) and
\begin{equation*}
n_{x,z}-I\equiv T^{h-1}(xE_{13}+xE_{24}+zE_{14})\pmod{T^h}.
\end{equation*}
The scalar character of \(c_x\), and all its ordinary phases, are retained in \(W_0(Z_{x,z})\); their values are not needed. Conjugating \({\varkappa}_t\) from \eqref{eq:adjacent-ramified-25} by \(n_{x,z}\) changes its ordinary value by exactly
\begin{equation*}
\Psi\!\left(t\tr
  (\bar {M_{H_0}}[L_X,xE_{13}+xE_{24}+zE_{14}])\right)=\Psi(tx).
\end{equation*}
The equality follows from the \(E_{43}\)-term of \(L_X\) paired with \(E_{24}\); its other possible contributions have zero trace. For \(h\ge2\), every higher commutator is above depth \(2h\). When \(h=1\), the upper residue is \(I+U_0\), with \(U_0=x(E_{13}+E_{24})+zE_{14}\). Directly \(U_0^2=0\) and \(L_XU_0=0\), so its conjugation is \(L_X\mapsto L_X+U_0L_X\), with exactly the same trace \(x\). Terms involving a positive-depth coefficient of the upper factor have depth at least three and are again trivial. Therefore
\begin{equation}
\vartheta_\tau(u_t)W_0(\Delta_tZ_{x,z})
       =\Psi(tx)W_0(Z_{x,z}).                                  \label{eq:adjacent-ramified-27}
\end{equation}

Finally, \(Z_{0,z}\in N_4\mathsf K_{h+1}^{(4)}\). Its leading upper and lower terms are \(T^{h-1}zE_{14}\) and \(T^{h+1}zn_0^{-2}L_{14}\). The Gaussian correction again has zero trace, since
\(\tr(\bar {M_{H_0}} E_{14}L_{14})=0\). Its linear trace is identically zero, by \([M_{\rho^\circ},{M_{H_0}}]=0\) and \(\tr({M_{H_0}}E_{14})=0\). Hence
\[
W_0(Z_{0,z})=1\qquad(z\in k).
\]

Substituting \eqref{eq:adjacent-ramified-24} and \eqref{eq:adjacent-ramified-27} into \eqref{eq:adjacent-ramified-22}, and summing the field character as in \eqref{eq:adjacent-ramified-16}, gives
\begin{equation*}
\begin{aligned}
 &\sum_{u\in\mathcal U}\vartheta_\tau(u)
        W^\circ(P_0(M_{B^{-1}u}))\\
 &\quad=\Xi_\pi(\rho^\circ)^{-1}q^{-4}
       \sum_{t,x,z\in k}\Psi(tx)W_0(Z_{x,z})\\
 &\quad=\Xi_\pi(\rho^\circ)^{-1}q^{-4}\,q\sum_{z\in k}W_0(Z_{0,z})
       =q^{-2}\Xi_\pi(\rho^\circ)^{-1}.
 \end{aligned}
\end{equation*}
The nondegenerate finite additive pairing removes the scalar middle character; it is never declared trivial. This proves the asserted finite identity for every \(h\ge1\). 

\end{proof}

\begin{proof}[Proof of Theorem~\ref{thm:adjacent-ramified-quadratic-test}]
By Theorem~\ref{thm:quadratic-unramified-unit-lift}, the rank-two lift to \(L\) has coefficient \(\beta_\tau\) and field character
\begin{equation*}
\lambda_{\tau,L}=\unr_{E_\tau L}(-1)
                  (\vartheta_\tau\circ N_{E_\tau L/E_\tau}).
\end{equation*}
Unramified twisting gives
\(\eps_L(s,\rho_\tau|_{W_L},\psi_F\circ\Tr_{L/F})=-\eps_F(s,\tau,\psi_F)^4\), since \(r_\tau\) is odd. Because \(m<r_\tau/2\), twisting by \(\Gamma\) replaces the quadratic coefficient by \(\beta_\tau+H\). On the ordinary type group the quadratic determinant term has valuation at least \(a=m+1\), and the remaining trace term is in the ordinary range of \(\Gamma\). The rank-two one-coset Godement--Jacquet calculation therefore gives the ratio
\begin{equation*}
\Gamma(g_\tau(H))^{-1}
       \lambda_{\tau,L}(1+H/\beta_\tau)^{-1}.
\end{equation*}
The trace phases agree because scalar matrices have trace zero in rank two. The last argument is a unit, so its unramified factor is one. Unramified induction therefore gives the exact quotient
\[
 \frac{\eps_F(s,\Sigma_\Gamma\otimes\rho_\tau,\psi_F)}
      {\eps_F(s,\tau,\psi_F)^4}
 =-\Gamma(g_\tau(H))^{-1}
  \vartheta_\tau\left(N_{E_\tau L/E_\tau}(1+H/\beta_\tau)\right)^{-1}.
\] Equivalently, if \(f_H(Z)=N_{L/F}(Z-H)\) and \(\Xi_\pi=\unr_L(-1)\Gamma\), the value is
\begin{equation*}
\Xi_\pi(g_\tau(H))^{-1}\vartheta_\tau(f_H(\beta_\tau))^{-1}
                    q^{4r_\tau(1/2-s)}.
\end{equation*}
This retains the quartic uniformizer sign; \(v_L(g_\tau(H))=-r_\tau\) is odd.

For the original JPSS integral work before dividing the last
two basis vectors by \(T\). At \(\diag(g,I_2)\) compare the
right upper rectangle with its conjugate on the left.
Taking the first column in \(T^{h+1}\OO^2\) gives
\(\mathbf r_2g\equiv\mathbf r_2\pmod{T^{h+1}}\), since
\(a+1=2(h+1)\). Modulo \(N_2\) we can therefore write
\(g=\diag(z,1)k\), \(k\in\mathsf K_{h+1}^{(2)}\), by
clearing the upper right entry. The ordinary quadratic law
removes \(k\) up to a nonzero scalar. At \(\diag(z,1)\)
the right action of \(1+tE_{12}\), \(t\in T^{h+1}\OO\),
has value \(\psi_a(-t)\) since \(G_{21}=1\).
The left value is \(\psi_a(-zt)\), so \(z\in 1+T^{h+1}\OO\).
On the resulting single quotient cell the upper left
quartic block is \(G\), hence the two ordinary characters
cancel. Its determinant is a unit and the integral is \(C_0\).

Lemmas~\ref{lem:adjacent-ramified-column}, \ref{lem:adjacent-ramified-field-quotient} and~\ref{lem:adjacent-ramified-finite-coefficient}, including the unit-support calculation for \(h=1\), give the normalized dual integral
\begin{equation*}
J_s(W^\circ,W_\tau)=C_0\Xi_\pi(\rho^\circ)^{-1}\vartheta_\tau(B)^{-1}.
\end{equation*}
To return to the original polynomial basis, put \(S=\diag(I_2,TI_2)\). Direct multiplication gives
\begin{equation*}
SP_0(g)n_+(\mathbf c\mathbf r_2)S^{-1}
   =T^{-1}P_0(T^2g)n_+(T^{-1}\mathbf c\mathbf r_2).
\end{equation*}
The quotient measure is unchanged by the central translation. The column substitution contributes \(q^{-2}\), and the determinant weight contributes \(q^{4s}\). Consequently the original dual integral is
\begin{equation*}
\omega_\pi(T)^{-1}\omega_\tau(T)^{-2}
 q^{-4(1/2-s)}J_s(W^\circ,W_\tau).
\end{equation*}
The JPSS quotient for \(\psi_a\), followed by additive-character covariance, is therefore
\begin{equation*}
\eps_F(s,\pi\times\tau,\psi_F)
 =\Xi_\pi(g_\tau(H))^{-1}\vartheta_\tau(f_H(\beta_\tau))^{-1}
                  q^{4r_\tau(1/2-s)}.
\end{equation*}
Indeed \(\rho^\circ=T^{2a-1}g_\tau(H)\), \(B=T^{4a-2}f_H(\beta_\tau)\), \(\Xi_\pi(T)=\omega_\pi(T)\), and \(\vartheta_\tau(T)=\omega_\tau(T)\); additive-character covariance cancels the resulting central powers and changes the exponent to \(8a-4=4r_\tau\). This is the independently computed arithmetic value.

The automorphic Euler factors are one by unequal supercuspidal ranks. On the Weil side the dominant tensor has positive pure break \(r_\tau/2\), hence no inertia invariants, Swan conductor \(4r_\tau\), and trivial Euler factor; the same holds for duals. Replacing both labels by their contragredients proves the dual assertion. The already fixed central-character and determinant identities, together with the standard additive-character covariance, give every nontrivial \(\psi\).
\end{proof}

\begin{corollary}[Quadratic scalar twists]
\label{cor:adjacent-ramified-scalar-twists}
Under the hypotheses of Theorem~\ref{thm:adjacent-ramified-quadratic-test}, let \(\tau_0\) be scalar-minimal of Swan conductor \(2m+1\), and let \(\chi\) be a quasi-character of \(F^\times\) with \(\Sw(\chi)\le m\). Then the same local-factor comparison holds for \(\pi_\Gamma\times\tau\), where \(\tau=\tau_0\otimes(\chi\circ\det_F)\).
\end{corollary}
\begin{proof}
Transfer the scalar twist to the quartic representation. Its exact label is
\begin{equation*}
 \Gamma_\chi=\Gamma(\chi\circ N_{L/F}),\qquad
 \Xi_{\pi_\chi}=\unr_L(-1)\Gamma_\chi
               =\Xi_\pi(\chi\circ N_{L/F}).
\end{equation*}
Twisting the inducing maximal simple type by \(\chi\circ\det_F\) gives \(\pi_{\Gamma_\chi}=\pi_\Gamma\otimes(\chi\circ\det_F)\), and induction gives
\(\Sigma_{\Gamma_\chi}=\Sigma_\Gamma\otimes\chi\). If \(c_\chi\in F\) is an ordinary coefficient for \(\chi\), take \(H_\chi=H+c_\chi\). Since \(v_F(c_\chi)\ge-m\), its leading residue only adds an element of \(k\); the degree-four leading residue and Swan conductor \(m\) are preserved. The theorem therefore applies to \(\pi_{\Gamma_\chi}\times\tau_0\).

This transfer retains every scalar value. In particular
\begin{equation*}
 \Xi_{\pi_\chi}(T)=-\Gamma(T)\chi(T)^4,
 \qquad \omega_\tau(T)=\lambda_0(T)\chi(T)^2.
\end{equation*}
On the quadratic type field the twisted label is
\(\vartheta_\tau=\lambda_0(\chi\circ N_{E_0/F})\), with coefficient \(\beta_0+c_\chi\); the quadratic determinant error on the ordinary type group is beyond the conductor of \(\chi\). There is consequently no omitted unramified or principal-unit factor. Explicitly the factor for \(\psi_F\), divided by \(\eps_F(s,\tau_0,\psi_F)^4\), is
\begin{equation*}
 -\Gamma_\chi(g_0(H_\chi))^{-1}
   \lambda_0\left(N_{E_0L/E_0}(1+H_\chi/\beta_0)\right)^{-1},
 \qquad g_0(Z)=N_{E_0/F}(Z-\beta_0).
\end{equation*}
The JPSS scalar-twist identity and the established rank-two twist compatibility identify the two pairs with the original twisted pair and its tensor parameter. The central-character identities \(\omega_{\pi_\chi}=\omega_\pi\chi^4\) and \(\omega_\tau=\omega_{\tau_0}\chi^2\) give the same additive-character covariance. Duals and Euler factors follow from the theorem.
\end{proof}

\subsection{The mixed period for two positive quartic character levels}
\label{rev-mix-main}

Let \(F=k((T))\) have characteristic two, and let \(F\subset K\subset L\)
be the unramified quadratic tower. Write \(O=O_F\), \(q=|k|\),
\(U^i=1+T^iO\), and \(\psi(x)=\Psi([T^0]x)\), where \(\Psi\) is
a nontrivial additive character of \(k\). Additive measures are self-dual
for \(\psi\); thus \(\vol(T^iO)=q^{1/2-i}\).
Let the quartic source have character
\(\Gamma=\lambda(\xi\circ N_{L/K})\), with successive positive
Swans \(h_0=\Sw(\lambda)<m=\Sw(\xi)\).
Choose its ordinary coefficient \(T^{-m}H\), with
\(H=t+T^{m-h_0}c_L\), where \(t\bmod T\) generates \(k_2/k\)
and \(c_L\bmod T\) generates \(k_4/k_2\).
Let the minimal quadratic test have ordinary coefficient \(T^{-a}X\),
field \(E=F[X]\), and extended type character \(\vartheta_\tau\).
Here \(X^2+p_EX+n_E=0\), \(p_E=Tp_\tau\), \(n_E=Tn\), and
\(n\in O^\times\). Norms throughout are determinants of multiplication.

\begin{theorem}[Quadratic comparison above the two quartic character levels]\label{rev-mix-theorem}
Suppose \(r=2a-1>2m\). Put \(A=T^{a-m}H\),
\(R=T^{-1}N_{LE/L}(X+A)\), and \(B_E=T^{-2}N_{LE/E}(X+A)\).
For spectral parameter \(s_{\rm sp}\) and the character \(\psi\)
fixed above, the quartic--quadratic epsilon factor is
\[
 -\Gamma(T^{-r}R)^{-1}\vartheta_\tau(T^{-2r}B_E)^{-1}
       q^{-4r(s_{\rm sp}-1/2)} .
\]
The identity includes inseparable \(E/F\).
\end{theorem}

\subsubsection{The mixed period and the projected quadratic vector}

Put \(d=a-m,\ D=m-h_0,\ h=2d+D-1,\ b=\lfloor m/2\rfloor+1\) and
\(s_0=\lfloor h_0/2\rfloor+1\). For \(v\in L\) or \(E\) write
\(M_v\) for multiplication by \(v\) in the respective bases
\[
 (1,H,e_*,He_*),\qquad (1,X),\qquad
 e_*=T^{-D}(H^2+p_tH+n_t),
\]
where \(p_t=\Tr_{K/F}t,\ n_t=N_{K/F}t\).
Indeed \(e_*=c_L(p_t+T^D c_L)\), so the first list is an integral
basis. Write \(\rho(v)=e_4^*M_v\); this is an integral isomorphism
by the nondegenerate multiplication pairing on \(k_4\).
The coefficient of \(He_*\) in \(H(He_*)\) will be denoted by
\(b_4=(M_H)_{44}\).

\begin{lemma}[Restriction of the quartic vector to the mirabolic subgroup]\label{rev-mix-seed}
The quartic Whittaker vector restricted to the mirabolic
subgroup has support \(N_4 H^1\) intersected with that subgroup.
There its value at \(nh\) is \(\psi_N(n)\theta(h)\), where
\(\psi_N(n)=\psi(T^{-m}(n_{12}+n_{34})+T^{-h_0}n_{23})\).
\end{lemma}
\begin{proof}
Put \(A_i=1+T^i\End_{O}(O_L)\) and
\(B_i=1+T^i\End_{O_K}(O_L)\).
Put \(\ell=\lceil m/2\rceil\) and \(j_0=\lceil h_0/2\rceil\).
The simple-character and Heisenberg groups are
\[
 H^1=U_L^1 B_{s_0}A_b,\qquad J^1=U_L^1 B_{j_0}A_\ell .
\]
Indeed a defining sequence has coefficients \(T^{-m}t,T^{-m}H\).
On the \(K\)-semilinear summand \(\operatorname{ad}(t)\) is a unit.
On the \(K\)-linear summand at the next critical depth the reduction
of the commutator is \(\operatorname{ad}(\bar c_L)\), whose kernel
is \(k_4\). The two critical exponents are therefore \(-m,-h_0\);
the simple-character recursion gives the displayed groups. It gives
\(\Gamma\) on \(U_L^1\), the ordinary matrix trace on \(A_b\),
and \(\xi(\det_K g)\psi_K(T^{-h_0}\tr_K(c_L(g-1)))\)
on \(B_{s_0}\).

The change to the split basis \((1,t,e_*,te_*)\) is the identity
modulo \(T^D\). Since \(j_0+D\ge\ell,\ s_0+D\ge b\), one may use
the split \(B_i\) modulo the corresponding \(A_i\).
The intersections with upper unipotents are their full upper subgroups
at depths \(\ell,b\), multiplied respectively by the upper cross block
\(M_z\) for \(z\in T^{j_0}O_K,T^{s_0}O_K\). In fact comparison of
the first column modulo \(T^i\) absorbs the field multiplier into \(B_i\),
and upper triangularity modulo the deeper lattice gives this description.
More explicitly, let \(S\) take type coordinates to split
coordinates. Write \(M_H^{\rm sp}=S M_H S^{-1}\) and
\(M_t^{\rm sp}=\diag(M_t,M_t)\).
If \(1+Y\) belongs to the split \(B_{s_0}\), use the same
matrix in type coordinates. Its character there is
\[
 \theta(1+Y)=\xi(\det_K(1+Y))\,
 \psi\!\left(T^{-m}\tr((M_H-M_t^{\rm sp})Y)\right).
\]
Indeed the ordinary correction on \(A_b\) has linear term
\(\tr(M_H^{\rm sp}(SYS^{-1}-Y))\), with product error of
depth at least \(2s_0+D>m\). The original split character
has trace term \(\tr((M_H^{\rm sp}-M_t^{\rm sp})Y)\) in the same
scale. Adding gives the formula. For the upper cross block
the trace reduces to \(T^D Y_{23}\), and on the first diagonal
block it is zero. The Hessenberg entries on \(A_b\) now give
\(\theta=\psi_N\) on \(N_4\cap H^1\).
The indices of the two upper intersections and of \(H^1\) in \(J^1\) are
\(q^{4(b-\ell)+2(s_0-j_0)}\) and its square. At the first grade the
dimensions are \(6-2,16-8\), and at the second they are \(2,8-4\).
Thus the upper subgroup projects to a Lagrangian and its generic
projector has rank one. Its matrix coefficient on \(J^1\) vanishes
off \((N_4\cap J^1)H^1\) by the character formula for a finite
Heisenberg representation. Finally, the integral last-row isomorphism
\(\rho\) forces the field multiplier of a mirabolic element of
\(L^\times B_{j_0}A_\ell\) to be in \(U_L^{j_0}\).
Such elements are already in \(J^1\). Compact induction gives the assertion.
\end{proof}

\begin{lemma}[The Rankin--Selberg factor for the Levi of type \((4,2)\)]
\label{lem:local-transfer-quartic-quadratic}
Let \(\pi\) and \(\tau\) be supercuspidal representations of
\(\GL_4(F)\) and \(\GL_2(F)\), with \(F=k((T))\)
of characteristic two. For the standard Whittaker datum attached to
\(\psi\) and its self-dual root measures, the Langlands--Shahidi
factor for the Levi representation \(\pi\otimes\tau^\vee\) of
\(\GL_6\) equals \(\gamma(s,\pi\times\tau,\psi)\)
in the Rankin--Selberg normalization.
\end{lemma}
\begin{proof}
Let \(I_{4,2}(s)\) denote normalized induction from
\(\pi|\det|^s\otimes\tau^\vee\), and \(I_{2,4}(s)\) induction
from the same blocks in reverse order. Let \(M(s)\) be the
unnormalized intertwiner from the first to the second, and write
\(J_{4,2},J_{2,4}\) for the open-cell Jacquet functionals, using
the same two Levi functionals in the respective orders. The
coefficient \(C_\psi(s)\) is defined by
\[
       J_{4,2}=C_\psi(s)\,J_{2,4}M(s).
\]
There is just one summand in the adjoint action of this split
maximal Levi on the Lie algebra of the dual radical.

First use the order \((2,4)\) of Lemma~\ref{lem:direct-jpss}.
For inducing data \(\tau^\vee|\det|^z\otimes\pi\), the ratio of
the Jacquet functional \emph{after} intertwining to the initial
one is exactly \(\gamma(1-z,\pi\times\tau,\psi)\).
Indeed, the powers of \(\omega_\tau(-1)\) in
\eqref{eq:normala} and \eqref{eq:normalb} are both one in
characteristic two. Signed and unsigned permutation representatives
coincide. The calculation of this ratio works for arbitrary
\(\psi\) with its self-dual measures. In \eqref{eq:normala} the
two column coordinates and the remaining unipotent coordinate
are Fourier dual to the three quotient coordinates at the identity.
The measure \(|\det g|^{-2}d_{\rm add}g/dt\) has precisely that
density there. In \eqref{eq:normalb} the eight additive coordinates
of \(Y\) become four coordinates of \(A\) and four of \(g\),
with the indicated determinant power. Integrating the section
in \(Z\) with that same measure gives one. Hence no additional
volume of the valuation ring occurs.

Now pull \(I_{4,2}(s)\) back by \(g\mapsto w_6g^{-t}w_6\), where
\(w_6\) reverses the coordinates, and twist both blocks by
\(|\det|^s\). The data become \(\tau|\det|^s\otimes\pi^\vee\).
The cross block changes by negative transpose and row and column
reversal, preserving its measure. Each Levi functional is transported
in both integrals, and the character becomes \(\bar\psi\).
The preceding ratio with \(z=s\) is therefore
\[
 C_\psi(s)^{-1}
   =\gamma(1-s,\pi^\vee\times\tau^\vee,\bar\psi)
   =\gamma(s,\pi\times\tau,\psi)^{-1}
\]
by the local functional equation. This also fixes the direction of
the quotient used below.
\end{proof}

\begin{proposition}[The mixed period with its Haar measure]\label{rev-mix-canonical}
Let \(Z_*=[P\;P C_*]\) be the unique solution in
\(\Hom_F(L,E)\) of
\(XZ_*-Z_* A=T^{a+1}1_E\otimes e_4^*\).
Set \(\Delta=\diag(T^d,1)\) and
\(h(K_1,Y)=\left(\begin{smallmatrix}K_1&Y\\0&I_2\end{smallmatrix}\right)\).
In the local coefficient the only undetermined scalar is
\[
\begin{split}
 M={}&|\det P|\!\int W_\pi(M_R^{-1}h(K_1,Y)M_R)
 W_{\tau^\vee}(\Delta K_1^{-1}\Delta^{-1})\\
 &\quad{}\cdot\psi\!\left(-T^{-h_0}
       ((K_1^{-1}-I)C_*+K_1^{-1}Y)_{21}\right)\,dK_1\,dY .
\end{split}
\]
The domain is \(P(K_1-I),PY\in T^{a+1}M_2(O)\), \(K_1\) invertible.
With these measures, the formula of Theorem~\ref{rev-mix-theorem}
is equivalent to the identity \(M=q^{-3a-m-2h_0}\).
\end{proposition}
\begin{proof}
We use trace-dual coordinates on the two cross blocks.
On \(\Hom_F(E,L)=L^2\)
the difference of the two coefficients is \(T^{-a}D_A\), with
\(D_A=\left(\begin{smallmatrix}A&1\\Tn&A+p_E\end{smallmatrix}\right)\).
Its second pivot is \(TR\). It maps
\(F_+=T^{-1}O_L\oplus O_L\) bijectively onto \(F_0=O_L^2\).
On the other block put \(G_-=T^{a+1}O_L\oplus T^aO_L\) and
\(G_0=T^{a+1}O_L^2\). The trace pairing
\(\psi_L(T^{-a}y^{\mathsf t}D_A x)\) identifies \(F_+/F_0\) with
the dual of \(G_-/G_0\). On their first and second residue coordinates
it is \(\Psi(\Tr_{k_4/k}(\bar n\,y x))\).

Use the quartic seed of Lemma~\ref{rev-mix-seed} and the
quadratic dual seed on \(N_2J_\tau\), both normalized at one.
In particular the quadratic seed here has Kirillov function
\({\bf1}_{U^{\lceil a/2\rceil}}\), before the projection below.
For a section with values in this tensor line supported on
the lower cosets \(G_-/G_0\), written \(\phi(y)\),
Gauss factorization gives the unnormalized intertwiner
on an upper block \(x\) as the integral in \(y\in G_-\) of
\[
 |\det(1-yx)|^{s_{\rm sp}-3}
 \bigl(\pi(1-xy)\otimes\tau^\vee((1-yx)^{-1})\bigr)\phi(y).
\]
The substitution from the lower unipotent has Jacobian
\(|\det(1-yx)|^{-6}\) and the parabolic modulus contributes its
third power. On \(F_+\) this is the finite pairing above times
\(\vol(G_0)\). In fact the diagonal products have
quartic depth \(a\) and lower quadratic block depths
\(\left(\begin{smallmatrix}a&a+1\\a-1&a\end{smallmatrix}\right)\);
ordinary matrix traces apply and inverse-square errors have depth
at least \(a-2>0\) after pairing. For \(x\notin F_+\) work off the null set
\(\det(1-yx)=0\). Then \(u=x(1-yx)^{-1}\) is also outside
\(F_+\). Otherwise the columns of \(yu\) have depths at least
\(a-1,a\), so \(x=u(1+yu)^{-1}\) belongs to \(F_+\).
Write \(u\in T^{-j}F_+\setminus T^{1-j}F_+\), \(j\ge1\).
Translating \(y\) by \(v\in T^{j-1}G_0\) changes the two diagonal
operators on the right by \(1-uv,(1-vu)^{-1}\). Their joint action
is the character \(\psi(\tr((u\beta_\tau-\beta_\pi u)v))\),
nontrivial by the annihilator calculation. Indeed \(D_A F_+=F_0\),
so the annihilator of \(T^{j-1}G_0\) is \(T^{1-j}F_+\).
Here \(uv\) has depth at least \(a-1\), and the two columns
of \(vu\) have depths at least \(a-1,a\). Since \(a>m>h_0\ge1\),
these give \(uv\in T^b M_4(O)\) and \(vu\in\frP_E^a\)
by the period-two order. Replacing \(y\) by \(y+v\) replaces
\(u\) by \(u(1-vu)^{-1}\), with difference in
\(T^{a-1-j}F_+\), and preserves the determinant modulus.
Thus \(j\) is constant on this ball. For fixed \(j\) the set of
such \(y\) is a union of compact cosets of \(T^{j-1}G_0\).
Each integral vanishes by orthogonality. Sum first in the
convergence chamber of the intertwiner. The resulting restriction
to the opposite open cell is compactly supported on \(F_+\).
Hence the stabilized Jacquet integral of Lemma~\ref{lem:direct-jpss}
is already given by this compact integral there, and the identity
extends by continuation.

For the adapted simple-root coefficients
\((T^{-m},T^{-h_0},T^{-m},T,T^{-a})\), the lower coset \(Z_*+G_0\)
pairs with the upper boundary character \(x\mapsto\psi(Tx_{41})\).
Indeed \(D_AF_0=O_L\oplus TO_L\), so the annihilator of
\(F_0\) is \(G_-\). The boundary character kills \(F_0\),
placing \(Z_*\) in \(G_-\), and the annihilator of \(F_+\)
is exactly \(G_0\). The opposite Jacquet integral of the
characteristic section of this coset is therefore
\(\vol(F_+)\vol(G_0)=q^{4-8a}\).
To compute the source use \(Z=[Z_1\;Z_2]\) on the same coset.
The open-cell Levi arguments are
\(\left(\begin{smallmatrix}0&I\\-Z_1&-Z_2\end{smallmatrix}\right)\)
and \(Z_1^{-1}\), with density \(|\det Z_1|^{-3}\) and character
\(\psi(-T^{-h_0}(Z_1^{-1}Z_2)_{21})\); indeed, for the open coordinate \([X_1\ X_2]\) the lower
block row before elimination is \([I\ X_1\ X_2]\), so
\(Z_1=X_2^{-1},\ Z_2=X_2^{-1}X_1\).
Inverting \(X_2\) and translating the two columns of \(X_1\)
contribute \(|\det Z_1|^{-4}\) and \(|\det Z_1|^{-2}\),
respectively, before the half-modulus.

For the five indicated coefficients \(\alpha_i\) take
\(t=\diag(t_1,\ldots,t_6)\), \(t_i/t_{i+1}=\alpha_i,\ t_6=1\).
Write \(t_{i:j}=\diag(t_i,\ldots,t_j)\). Right translation by
\(t\) gives the desired root characters in the opposite integral.
In the source the Levi blocks act instead by \(t_{3:6},t_{1:2}\).
Relative to \(t_{1:4},t_{5:6}\) these give
\[
 D_\pi=\diag(T^{m+h_0},T^{m+h_0},T^{m-1},T^{a-1}),
 \qquad D_\tau=\diag(T^{1-2m-h_0},T^{1-a-m-h_0}).
\]

For the centre calculation let \(f,g\) be the characteristic
polynomials of \(A,X\). If \(h_A=T^{3d+D}\), then
\(Z_*q(A)=T^{a+1}h_A q(X)/f(X)\) for \(\deg q<4\): multiplication
by \(A\) and reduction modulo \(f\) give the displayed Sylvester
equation. In particular the kernel is spanned by \(g(A),Ag(A)\);
\(Z_1=P\) is invertible and
\(v_F(\det P)=2a+5d+2D-2\), by evaluating at \(1,H=A/T^d\).
We use \(g(A)=TR,\ f(X)=T^2 B_E\). Write \(g_*=T^{-r}D_\pi
 \left(\begin{smallmatrix}0&I\\ P&PC_*\end{smallmatrix}\right)\).
Reduction of \(R e_*\) and \(RHe_*\) modulo \(f\) gives
\[
 Z_*(R e_*)=T^{a+d},\qquad
 Z_*(RHe_*)=T^a(X+p_E+T^d b_4).
\]
In fact the quotients on division by \(f\) are
\(T^{-1-2d-D}\) and
\(T^{-1-3d-D}(Z+p_E+T^dp_t+\Tr_{L/F}A)\), respectively.
Thus \(g_*M_R\) is upper unipotent with first superdiagonal
\[
 p_t+T^{-d}p_E,\qquad T^{-h}(T^{2d-1}b_4+T^{d-1}p_E),
 \qquad b_4+T^{-d}p_E .
\]
Here the first two rows are \(T^{-h}\) times the last two
rows of \(M_R\). Moreover
\[
 P=T^{a-1+3d+D}M_{B_E}^{-1}\Delta^{-1},\qquad
 D_\tau P^{-1}=T^{-2r}M_{B_E}.
\]
Also \((C_*)_{21}=T^{-d-D}(p_E+T^d p_t)\).
The last equality follows by evaluating \(e_*\) at \(H=X/T^d\).
At scale \(T^{-a}\) the quartic Whittaker argument is therefore
\(T^d p_t+p_E\), the quadratic argument is zero, and the
Jacquet argument cancels the first one.
The two field multipliers act by the specified characters:
\(R/n\in U_L^1\), and the test type is one-dimensional.
The central action \(\omega_\pi(T)=-\Gamma(T)\) supplies the minus
in the theorem.

Substitute \(Z=[PK_1\;\;P(C_*+Y)]\). Its Jacobian is
\(|\det P|^4\). A nonzero value of the quartic seed at a matrix whose
last row has minimum valuation \(v\) requires determinant valuation
\(4v\), since its compact support is contained in
\(N_4 F^\times\GL_4(O)\). The last row of the transported
matrix has minimum valuation \(r\) throughout the chosen coset:
the second row of \(Z_*\) is \(T^a\rho(R^{-1})\) and its variation
has depth \(a+1\). Hence \(|\det K_1|=1\) on support.
In particular \(Z_1\) ranges over a compact set with determinant
of fixed nonzero absolute value. Both \(X_2=Z_1^{-1}\)
and \(X_1=Z_1^{-1}Z_2\) are bounded there, so the Jacquet
cutoff introduces no boundary term at singular \(Z_1\).
The source integral is the integral in the proposition times the
two endpoint characters with their sign and \(q^{-4r s_{\rm sp}}\).
Indeed the two raw arguments are
\(T^r g_*h(K_1,Y)\) and
\(\Delta K_1^{-1}\Delta^{-1} T^{-2r}M_{B_E}\).
Move \(M_R^{-1}\) to the right in the first one and use the
character on each right field multiplier.
In detail, in an upper \(i\)-by-\((6-i)\) block the substitution
\(x=t_{1:i}x't_{i+1:6}^{-1}\) contributes
\(|\det t_{1:i}|^{6-i}|\det t_{i+1:6}|^{-i}\).
The half-modulus cancels its square root. The ratio of the
opposite to the source measure factors is therefore
\[
 \frac{|\det t_{1:4}|\,|\det t_{5:6}|^{-2}}
 {|\det t_{1:2}|^2|\det t_{3:6}|^{-1}}=q^{a-m-2h_0-2}.
\]
This factor multiplies the opposite volume \(q^{4-8a}\).
The spectral valuation on the source side is
\(v_F(\det D_\pi)+v_F(\det P)=4r\). Lemma~\ref{lem:local-transfer-quartic-quadratic} identifies the standard
local coefficient with the Rankin--Selberg factor. Applying the two
diagonal transports computed above gives the asserted normalization.
\end{proof}

\begin{lemma}[Support and value of the projected quadratic vector]\label{rev-mix-indicator}
For the minimal quadratic test let \(W_b\) be the Whittaker vector whose
Kirillov function for \(\psi_a(x)=\psi(T^{-a}x)\) is \({\bf1}_{U^b}\),
where \(1\le b\le\lceil a/2\rceil\). At a matrix \(g=\left(\begin{smallmatrix}A'&B'\\C'&D'\end{smallmatrix}\right)\)
with \(\det g\in O^\times\), its support is exactly
\[
                  N_{E/F}(D'+C'X)-\det g\in T^b O .
\]
On the support let \(r_g\in U^b\) be the unique solution of
\(r_g\det g=N_{E/F}(D'+r_g C'X)\), and put
\(v_g=r_g C'/D'\). With \(\bar X=p_E-X\),
\[
 W_b(g)=
 \vartheta_\tau\bigl(D'(1+\bar X v_g)\bigr)
 \psi_a\bigl(B'/D'+n_Ev_g\bigr).
\]
\end{lemma}
\begin{proof}
The minimal type is the character on
\(J_\tau=E^\times(1+\frP_E^a)\) given by
\(\vartheta_\tau\) on the field and by
\(\psi_a(\tr(M_XY))\) at \(1+Y\).
Here \(\frP_E=\left(\begin{smallmatrix}TO&TO\\ O&TO\end{smallmatrix}\right)\)
and \(\frP_E^2=T\left(\begin{smallmatrix}O&TO\\O&O\end{smallmatrix}\right)\).
The Whittaker function \(W_{\rm n}\) has support \(N_2J_\tau\),
with value prescribed by the two characters. The field multiplier
matching the lower row \((C',D')\) is \(e=D'+C'\bar X\).
If \(g=n j\) with \(j=e_0(1+Y)\), comparison of lower rows gives
\(e/e_0\in 1+\pp_E^a\). Indeed the row
\((y_{21},1+y_{22})\) is matched by \(1+y_{22}+\bar X y_{21}\)
in \(1+\pp_E^a\) for both parities, and field units normalize
the order, so one may put \(e_0\) on the right. It follows that
\(gM_e^{-1}\) has lower row \((0,1)\) and upper-left entry
\(\det(g)/N(e)\). The permitted values of this diagonal entry are
\(U^j\), \(j=\lceil a/2\rceil\), and its ordinary character is
trivial since \((M_X)_{11}=0\). In particular the Kirillov
function of \(W_{\rm n}\) is \({\bf1}_{U^j}\).

The vector \(W_b\) is therefore the sum of the right translates of
\(W_{\rm n}\) by \(\diag(r',1)\), \(r'\in U^b/U^j\).
A nonzero summand requires \(D'\in O^\times,C'\in O\):
\(N(D'+r'C'X)\) is a unit, and the two summands have opposite
valuation parities in \(E\). Conversely, for such lower rows the map
\[
             r'\longmapsto r'\det(g)/N(D'+r'C'X)
\]
has unit difference quotient on \(U^b\). In fact the numerator of
the divided difference, after removing \(\det g\), is
\(D'^2+n_E C'^2 r'r''\), a unit. Hensel lifting identifies the
image with the ball about \(\det(g)/N(D'+C'X)\) of depth \(b\).
The displayed support criterion is precisely the condition that this
ball contain \(1\). There is then one contributing coset modulo
\(U^j\). Evaluate it at its unique representative \(r_g\) giving
value \(1\) under the map. Direct matrix multiplication yields
\[
 g\diag(r_g,1)=
 n(B'/D'+n_E v_g)M_{D'(1+\bar X v_g)},\qquad
 n(x)=\begin{pmatrix}1&x\\0&1\end{pmatrix}.
\]
This proves the formula for the field character.
\end{proof}

\subsubsection{The two Schur factors on the quadratic support}

\begin{lemma}[The two Schur factors on the support]\label{rev-mix-chart}
After two unipotent integrations the quartic source is a rank-two
Whittaker value on \(K/F\). The quadratic test in the same integral
has both of the Schur factors of the field multiplier. After separating
a central scalar its test vector is the vector in
Lemma~\ref{rev-mix-indicator}, translated by an upper unipotent and
twisted by the determinant.
\end{lemma}
\begin{proof}
In the open cell of Proposition~\ref{rev-mix-canonical} let \(g\)
be the quartic argument after multiplying by \(T^{-r}\), so its
end field element is \(R^{-1}\) at the centre. Both raw vectors here are normalized at the
identity. The dual quadratic seed is the vector of
Lemma~\ref{rev-mix-indicator} for \(\tau^\vee\) at
\(j=\lceil a/2\rceil\). Match the last row of \(g\)
by \(M_{\varphi^{-1}}\) and let \(y\) be row three of \(gM_\varphi\).
The independent coordinates are \(u=\rho(\varphi)\) and \(y\):
\(u_1,u_2,u_3\in TO,\ u_4\in n+TO,\ y\in(T^{1-d}O)^4\).
This follows from the inverse formulas
\(\operatorname{row}_2 Z=T^a\rho(\varphi^{-1})\),
\(\operatorname{row}_1 Z=T^{a+d}yM_{\varphi^{-1}}\).
At the centre the third row has third entry \(1\) and fourth entry
\(b_4+T^{1-d}p_\tau\); all its entries are in \(T^{1-d}O\).
The Jacobian is \(|T|^{8a+4d}\).

For the supported source put \(y_3=(1+z_3)^{-1}\),
\(A_0=y_1/y_3,\ B_0=y_2/y_3\), and set
\(v=T^{-h}(u_1-u_3 A_0),\ w=T^{-h}(u_2-u_3B_0)\).
Let \(\gamma=w+v\bar t,\ \nu=N_{K/F}\gamma,\ \bar t=p_t-t\).
Write \((q_1,q_2,q_3,q_4)=e_3^*M_\varphi\) and put
\[
 G=T^{-h}
 \begin{pmatrix}q_1-q_3A_0&q_2-q_3B_0\\u_1-u_3A_0&u_2-u_3B_0\end{pmatrix}.
\]
The following formulas specify the complete inverse chart:
\[
\begin{gathered}
 C=u_4w+n_tu_3v,\qquad H_1=u_3(w+p_tv)+u_4v,\\
 A_0=(B_0 H_1+T^D u_3v+T^h{z_4})/C,\\
 u_1=T^h v+u_3 A_0,\qquad u_2=T^h w+u_3 B_0 .
\end{gathered}
\]
The independent restrictions are \(v\in T^{s_0}O,\ w\in U^{s_0},\
B_0,{z_4},z_3\in T^b O,\ y_4\in T^{1-d}O\). To verify both
directions use Lemma~\ref{rev-mix-seed}. Upper elimination on
\(gM_\varphi\), whose first two rows are \(T^{-h}\) times the third
and fourth rows of \(M_\varphi\), first requires \(y_3\in U^b\),
\(A_0,B_0\in T^bO\). Indeed a mirabolic element of \(H^1\) has its field multiplier
in \(U_L^{s_0}\) by the last-row pairing. Modulo \(T^b\) its
lower blocks are \(K\)-linear and the last row forces them to
be \(0,I\), since the second row determines a field multiplier.
Conversely the lower remainder after upper elimination is the
identity with third-row changes at columns \(1,2,3\) of depth
\(b\). Its ordinary character is trivial because
\(M_He_3=e_4\) in coordinate columns.
The top-left two-by-two lower representative
has last row \((v,w)\) and must agree modulo \(T^b\) with that of
\(M_\gamma\). The last condition is
\(\det G=\nu+{z_4},\ {z_4}\in T^bO\). Indeed commutation with
\(M_H\) gives
\[
 q_1=u_2-b_4u_1,\quad
 q_2=n_tu_1+(p_t-b_4)u_2+T^Du_3,\quad q_3=u_4-b_4u_3.
\]
Substituting these entries in the determinant gives exactly the
displayed formula for \(A_0\). Its denominator is a unit, and its
numerator has depth at least \(b\) since \(s_0+D\ge b\).
The Jacobian from \((u,y)\) to this parametrization contributes
\(|T|^{3h}\): two factors \(T^h\) from \(u_1,u_2\), the third from
the solution for \(A_0\).

For the source character set \(x=G_{12}\). The trace identity of
Lemma~\ref{rev-mix-seed} gives exactly \(\xi(\gamma)\)
on \(\diag(M_\gamma,I)\).
The ordinary diagonal remainder \(\det G/\nu\) has trivial character
in the \(K\)-seed since \((M_t)_{11}=0\). Thus the complete source
value is
\[
 \Gamma(\varphi)^{-1}\xi(\gamma)
 \psi\!\left(T^{-m}\bigl(y_4+x/w-n_t v(1+{z_4}/\nu)/w\bigr)
       +T^{-h_0-h}u_3(1+z_3)\right).
\]
The middle term is also the upper-unipotent argument in the
factorization \(G=n(x/w-n_t v(1+{z_4}/\nu)/w)
\diag(1+{z_4}/\nu,1)M_\gamma\).
In the test let \(S_1\) be the first block of
\((E_0,I)M_\varphi^{-1}\), with
\(E_0=\left(\begin{smallmatrix}A_0&B_0\\0&0\end{smallmatrix}\right)\).
Then
\[
 Z_1=T^a\diag(T^d,1)
       \begin{pmatrix}y_3&y_4\\0&1\end{pmatrix}S_1.
\]
After removing \(T^{-2r}\) the test argument is therefore
\(g_0\diag(1+z_3,1)n(T^d y_4)\), where \(g_0\) is its value
at \(z_3=y_4=0\). In the Kirillov model at \(t'\) the
\(y_4\)-phase including the source is
\(\psi(T^{-m}y_4(1+t'(1+z_3)))\).
Integration over \(T^{1-d}O\) gives its volume times the
condition \(t'(1+z_3)\in U^a\), already inside the seed support.
For \(z_3\in T^bO\) this requires \(t'\in U^b\), and the
remaining integration is on \(t'^{-1}-1+T^aO\). It gives
\[
 \vol(T^aO){\bf1}_{T^dO}(u_3){\bf1}_{U^b}(t')
    \psi(T^{-h_0-h}u_3(t'^{-1}-1)),
\]
since \(h_0+h+1-a=d\). The two volumes multiply to \(q^{d-a}\).

To record the remaining matrices write
\(M_\varphi=\left(\begin{smallmatrix}A_\varphi&B_\varphi\\
C_\varphi&D_\varphi\end{smallmatrix}\right)\) and
\(M_\varphi^{-1}=(R_{ij})\) in two-by-two blocks. The two test rows after the integrations are \((E_0,I)M_\varphi^{-1}=(S_1,S_2)\).
Since \(C_\varphi-D_\varphi E_0=T^h G\), block multiplication gives
\begin{equation}\label{rev-mix-schur}
 g_0=-\Delta R_{11}^{-1}G^{-1}D_\varphi\Delta^{-1},\qquad
 Q=S_1^{-1}S_2=R_{11}^{-1}R_{12}-T^{-h}R_{11}^{-1}G^{-1}.
\end{equation}
These matrices are the test argument and the matrix in the Jacquet
character \(\psi(-T^{-h_0}Q_{21})\).

Finally set \(c=w\) and divide \(u_3,u_4,v\) by \(c\), \({z_4}\)
by \(c^2\). This preserves the product domains, with \(w=1\) in the
new variables. The field element, \(G\), and \(g_0\) each have scalar
\(c\), whereas \(Q\) is invariant. With \(\sigma=\tau^\vee\) put
\(\Theta=(\Gamma|_{F^\times})^{-1}\xi|_{F^\times}\omega_\sigma\).
At \(t'\in U^b\) substitute \(c=t'c'\) in the scalar integral.
The remaining weight is \(\Theta(c')\psi(T^{-h_0-h}u_3 c')\), and
the test vector becomes \({\bf1}_{U^b}\Theta\).
On \(U^b\) the ordinary restrictions give
\(\Theta(t')=\omega_\sigma(t')\psi(T^{-a}q_0(t'-1))\),
\(q_0=T^d(p_t-\Tr_{L/F}H)=T^d b_4\).
Rank-two contragredience therefore expresses the test value as
\[
 \omega_\sigma(\det g_0)\psi_a(-q_0)W_b(g_0 n(q_0)).
\]
This finishes the chart and retains both factors in
\eqref{rev-mix-schur}.
\end{proof}

\begin{lemma}\label{rev-mix-line}
In the chart with \(w=1\), fix \(u_1,u_3,u_4,B_0\).
The integral on the resulting line vanishes unless
\(x=G_{12}\in T^{1-d}O\).
Each nonempty line in this range has a unique base with
\({z_4}=0\), and its inverse-determinant coordinate ranges over \(U^b\).
\end{lemma}
\begin{proof}
Use \(\alpha=T^{-h}A_0\) as line coordinate. Then
\[
 u_2=T^h+u_3B_0,\qquad v=T^{-h}u_1-u_3\alpha .
\]
Thus \(\varphi\) and \(x\) are fixed, including when \(u_3=0\).
At fixed \(v\) the change from \({z_4}\) to \(\alpha\) has
unit slope \(1/C\). At fixed \(\alpha\) the slope of \(u_1\)
in \(v\) is \(T^h\). Hence
\[
 dv\,dB_0\,d{z_4}=|T|^{-h}\,du_1\,dB_0\,d\alpha .
\]
Put \(\mathcal D=\det G\). The cuts are
\(T^h\alpha\in T^b O,\ v\in T^{s_0}O,\ \mathcal D-\nu\in T^b O\).
Fix a point \(\alpha_c\) of this set, write
\(\epsilon=\alpha-\alpha_c,\ n_c=\det G_c\) and put
\(\mu=q_3-u_3x\). Then
\[
 G=G_c+\epsilon D_\varphi e_1e_1^{\mathsf t},\qquad
 \mathcal D=n_c+\mu\epsilon .
\]
Since \(n_c e_1^{\mathsf t}G_c^{-1}=(1,-x)\), the rank-one inverse
in \eqref{rev-mix-schur} gives, with \(z=n_c/\mathcal D\),
\begin{equation}\label{rev-mix-testline}
 g_0=g_c\begin{pmatrix}z&s\\0&1\end{pmatrix},\qquad
 s=T^d(q_4-u_4x)\epsilon/\mathcal D .
\end{equation}
The change of the Jacquet argument in the scale \(\psi_a\) is
\(T(g_c)_{21}\epsilon/\mathcal D\), since \(a-h_0-h+d=1\).

Suppose \(v_F(x)=-e\le-d\). Translate by
\(\epsilon\in T^{m+e}O\). Since \(u_3\in T^dO\) we have
\(v_F(\mu)\ge d-e\), even when \(\mu=0\). Thus
\(z\in U^a\) and \(v\) changes by depth \(>m\).
All three cuts are preserved. The source character is constant,
since \(\xi\) is trivial past depth \(m\) and
\(x-n_t v\mathcal D/\nu\) is unchanged modulo \(T^{m+1}\).
On any ball meeting test support take \(\alpha_c\) there.
Lemma~\ref{rev-mix-indicator} applied at \(g_c n(q_0)\) gives
\((g_c)_{21}\in O\), so the Jacquet character is constant as well.
On the Kirillov vector \({\bf1}_{U^b}\Theta\) the triangular
matrix of \eqref{rev-mix-testline} acts by \(\psi_a(s)\), since
\(\Theta|_{U^a}=1\) and \(s\in T^a O\).
Modulo \(T^{a+1}\) one can replace \(\mathcal D\) by \(n_c\)
in \(s\). As \(v_F(q_4-u_4x)=-e\), this is a nontrivial additive
character of the translation ball, proving vanishing.

For \(x\in T^{1-d}O\), \(\mu\) is a unit. On
\(\alpha_c+T^bO\) the first two cuts persist, and
\(\mathcal D-\nu\) has unit difference quotient
\(\mu+u_3(p_t+n_t(v+v'))\). The same quotient is a unit between
any two admissible points. Hence the cut is this entire ball,
and Hensel lifting gives a unique zero of \(\mathcal D-\nu\).
Take this point as the new base. Then \(d\alpha=dz\),
\(z\in U^b\), and \(s=p(z-1)\) with
\(p=T^d(q_4-u_4x)/\mu\in TO\).
\end{proof}

\subsubsection{Stationary phase on the quadratic support}

\begin{proposition}\label{rev-mix-reduced}
On the remaining support the compact period reduces to four outer
variables and two inner variables. In the inner variables the gradient
of the phase has an invertible alternating reduction. After integration
in those variables the outer gradient has two transverse pairs.
\end{proposition}
\begin{proof}
Put
\[
\begin{gathered}
 u_3=T^d U,\qquad W=u_4,\qquad v_c=T^d V,\\
 b'=\max(b,d+D),\qquad J=\max(1,b+1-d-D).
\end{gathered}
\]
At \({z_4}=0\) the equation for \(x\) has the form
\[
 x=n_t v_c+(p_t-b_4)
       +T^{D-h}\frac{u_3W}{C}
       +T^{-h}\frac{N_{K/F}(W+u_3\bar t)}{C} B_0,\qquad
 C=W+n_tu_3 v_c .
\]
Thus the cut on \(x\) in Lemma~\ref{rev-mix-line} is precisely
\(B_0\in T^{b'}O\). In recovering \(u_1\) at fixed \(u_3,W,B_0\),
its divided difference in \(v_c\) equals \(T^h\) times a unit
congruent to one modulo \(T\). The numerator of the correction to
that unit is \(T^{-h}u_3(B_0N_{K/F}(W+u_3\bar t)+T^Du_3W)\),
up to unit denominators. Both terms have positive depth.
The change from \(u_1\) to \(v_c\) thus cancels
the factor \(|T|^{-h}\) in Lemma~\ref{rev-mix-line},
leaving \(dv_c\,dB_0\,dz\).
The slope of \(x\) in \(B_0\) has absolute value \(|T|^{-h}\).
In \eqref{rev-mix-testline}, \(p\) is a fractional linear function
of \(T^d x\) with unit difference quotient on \(TO\): \(q_3\) is
fixed and \(q_4\) is affine in \(x\) with slope in
\(T^{h+v_F(u_3)}O\). Hence \(p\in p_0+T^JO,\ p_0=p(B_0=0)\),
and \(dB_0=|T|^{h-d}dp\).

The integral lower-row requirement of Lemma~\ref{rev-mix-indicator}
adds \(v_c\in T^dO\). To check this, let \(r_1=\rho(\varphi^{-1})_1\).
Block inversion gives
\((g_c)_{21}=\pm T^{-h-d}r_1\det(g_c)\); alternatively this follows
by taking the lower-left cofactor of the two-by-two matrix
\((E_0,I)M_\varphi^{-1}|_{\{1,2\}}\).
Write \(\kappa_i=\rho^{-1}(e_i^*)\). At the base
\(\varphi=W+u_3\kappa_3+u_1\kappa_1+u_2\kappa_2\),
\(T^{-h}u_1\in v_c(1+TO)+T^{d+1}O,\ u_2\in T^hO\).
The first coordinate of \((W+u_3\kappa_3)^{-1}\) has depth at least
\(3v_F(u_3)+D\): it extracts the \(He_*\) coefficient, vanishes on
\(1,\kappa_3,\kappa_3^2\), and is divisible by \(T^D\) on all
powers of \(\kappa_3=H+b_4\), by \(H^2=n_t+p_tH+T^D e_*\).
Expansion of the inverse therefore gives
\(r_1\equiv W^{-2}u_1\bmod T^{h+d+1}\), using
\(2h,3v_F(u_3)+D\ge h+d+1\). This proves the lower-row cut.

To compute the phase put \(g'=g_0 n(q_0)\), with entries \(A',B',C',D'\).
Write \(v_z=v_c+u_3(n_c/z-n_c)/(q_3-u_3x)\) and let \(u_z\) be the near-zero
solution of \(1+p_tu_z+n_tu_z^2=n_c/z\).
Put \(\gamma_z=1+\bar t u_z\). This is the norm-adjusted source
argument. Indeed if \(u_z=v_z+\delta\), then
\(p_t\delta+n_t\delta^2={z_4}\), so
\[
 \xi(\gamma_z)/\xi(1+\bar t v_z)
  =\psi(T^{-m}n_t p_t v_z\delta/\nu)
  =\psi(T^{-m}n_t v_z{z_4}/\nu).
\]
The discarded term has depth \(2b+s_0-m>0\); the depth of \(\delta\)
is at least \(b\). Let \(v_g\) be the unique integral solution of
\(v_g/(1+p_Ev_g+n_Ev_g^2)=C'D'/\det g'\) and put
\(e_z=D'(1+\bar Xv_g)\). The divided difference in this equation
is a unit. By Lemma~\ref{rev-mix-indicator} the norm cut is
\(\mathcal H:\ N(D'+C'X)-\det g'\in T^bO\).
The phase before the scalar integral is
\[
\begin{aligned}
 \mathcal I(p,z)&=\Gamma(\varphi)^{-1}\xi(\gamma_z)\,
     \omega_\sigma(\det g')\vartheta_\tau(e_z)\psi_a(f),\\
 f&=T^d(x-n_t v_z)-T^{a-h_0}Q_{21}-q_0+B'/D'+n_E v_g .
\end{aligned}
\]
In particular the two inner variables have exact domain
\((p_0+T^J O)\times U^b\) with the additional norm cut \(\mathcal H\).
The outer variables satisfy
\[
       U\in O,\quad V\in T^{\max(0,s_0-d)}O,\quad
       W\in n+TO,\quad c\in U^{s_0}.
\]
Their weight is \(\Theta(c)\psi_a(TUc)\).
In the six additive Haar measures the total multiplier is
\[
 |\det P|^{-3}|T|^{8a+4d+3h}\,q^{d-a}\,|T|^{h-d+2d}.
\]
The density \(|\det P|^{-3}\) comes from the original open cell.
The endpoint normalization dividing the original characters is
\(C_{\rm end}=\Gamma(R)\lambda_\sigma(B_E)^{-1}\), where
\(\lambda_\sigma=\vartheta_\tau^{-1}\).

For the gradient at frequency \(T^{-a}\) define
\[
\begin{split}
 S_p\,dp+S_z\,dz={}&df-T^d\Tr_{L/F}(H\,d\varphi/\varphi)
 +T^d\Tr_{K/F}(t\,d\gamma_z/\gamma_z)\\
 &{}-p_E\,d\log\det g'+\Tr_{E/F}(X\,de_z/e_z).
\end{split}
\]
These coefficients describe the linear terms of the character
ratios on sufficiently deep cells. All arguments have expansions
with integral coefficients on the residue balls \(p\in TO,z\in U^1\),
including increments in the outer variables on their residue balls.
Write \(t_x=T^d x\).
The formula for \(p\) in \eqref{rev-mix-testline} has invertible
denominator in both directions. At \(B_0={z_4}=0\),
\(C=W+n_tT^{2d}UV\) and \(N(W+u_3\bar t)\) are units; the slope of
\(\varphi\) in \(x\) is
\(T^h u_3(H_1\kappa_1+C\kappa_2)/N(W+u_3\bar t)\).
Consequently
\(\varphi=W+T^dU\kappa_3+O(T^h),\ q_4\in T^dO\)
coefficientwise. At \(p=0\), \(x=q_4/W\in T^dO\).
Both field blocks \(R_{11}^{-1},D_\varphi\) are scalar modulo \(T^d\).
Their \(\Delta\)-conjugates, as well as that of \(G_c\), are integral
with unit determinant. Their values at \(p=0,z=1\) are lower
triangular modulo \(T\). Formula~\eqref{rev-mix-testline} implies
the same integrality for \(g'\) with \(D'\) a unit. The
\(\Delta\)-conjugate of \(R_{11}^{-1}G^{-1}\) is integral by
\eqref{rev-mix-schur}. Its original \(21\) entry is in \(T^dO\);
hence \(T^{a-h_0}Q_{21}\in TO\) coefficientwise,
since \(a-h_0-h=1-d\). Finally \(u_3/(q_3-Ut_x)\) is integral,
also at \(U=0\), and the two implicit equations for \(u_z,v_g\)
have unit derivatives.

The Jacobian of \((S_p,S_z)\) on the enlarged residue ball reduces to
\[
 \begin{pmatrix}0&\det g_c/(D')^2\\
                 \det g_c/(D')^2&0\end{pmatrix}\pmod T .
\]
All the logarithmic terms are in \(TO\) coefficientwise, since
\(\Tr_{E/F}(XO_E)\subset TO\). The pure second
derivatives of \(f\) vanish. Only \(B'/D'\) contributes to its mixed
derivative, because \(x\) is independent of \(z\) and all other
\(z\)-dependent summands have positive depth. In
\eqref{rev-mix-testline}, \(\partial_z(B'/D')=
(p+q_0)\det(g_c)/(D')^2\); \(p+q_0\) has zero residue.
Both gradient values vanish modulo \(T\) at \((p,z)=(0,1)\).
Indeed the reductions of the \(\Delta\)-conjugates of \(R_{11}^{-1}\)
and \(D_\varphi\) there are
\(\left(\begin{smallmatrix}W&0\\U&W\end{smallmatrix}\right)\):
the lower-left coefficient of \(M_{\kappa_3}\) in both diagonal
blocks is one and the product of the off-diagonal blocks has depth
\(2d\). The middle factor before inversion is
\(n(t_x)\left(\begin{smallmatrix}1&0\\V&1\end{smallmatrix}\right)\)
modulo \(T\). Thus the \(p\)-variation of \(B'/D'\) there equals
that of \(t_x\) modulo \(T\); their sum has zero residue in
characteristic two. The preceding derivative formula gives zero \(z\)-derivative modulo \(T\). Hensel lifting gives a unique analytic inner critical
section \((p_*,z_*)\equiv(0,1)\bmod T\). Its increments in outer
parameters have coefficients in \(TO\).

On this section set
\[
 f_o=(TUc+f)/T,\quad L_o=c\varphi,\quad K_o=c\gamma_z,\quad
 E_o=e_z/(c\det g').
\]
Then the outer integrand is
\(\Gamma(L_o)^{-1}\xi(K_o)\vartheta_\tau(E_o)\psi(T^{1-a}f_o)\).
Its additive phase has the following coefficientwise reduction:
\begin{equation}\label{rev-mix-outerphase}
           f_o=(1+c)U+(W+n)V\pmod T .
\end{equation}
Indeed to compute \(f\) modulo \(T^2\) it suffices to evaluate at
\((p,z)=(0,1)\); the two first derivatives of \(f\) there have
positive depth. Then \(T^d(x-n_t v_c)\in T^{2d}O\);
the upper-right entries of the three conjugated factors are in
\(T^{2d}O\), and the two diagonal entries of \(g_c\) agree modulo
\(T\). Thus \(B'/D'-q_0\in T^2O\). In \eqref{rev-mix-schur},
\(G_c^{-1}e_1=(1,v_c)^{\mathsf t}/n_c\) gives
\(-T^{a-h_0}Q_{21}\equiv T(U+WV)\bmod T^2\).
Finally \(v_g\equiv V\pmod T\).

At the outer frequency \(T^{1-a}\) the form is
\[
 \Omega=df_o-T^{d-1}\Tr_{L/F}(H\,d\log L_o)
       +T^{d-1}\Tr_{K/F}(t\,d\log K_o)
       +T^{-1}\Tr_{E/F}(X\,d\log E_o).
\]
The three field residues are \(cW,c,c^{-1}W^{-2}\), respectively
(the third residue is in \(O_E/\pp_E\)).
We have \(\Tr_{E/F}(X\pp_E)\subset T^2O\),
since \(\pp_E=OX+OT\), \(\Tr X=p_E\) and
\(\Tr(X^2)=p_E^2\); this includes \(p_E=0\).
Also \(\Tr_{L/F}(H)\in TO\) because \(D>0\).
In coordinates \(U,c,W,V\), the residue of \(\Omega\) is therefore
\begin{equation}\label{rev-mix-outergrad}
 (1+c,\ U+\eta/c,\ V,\ W+n),\qquad
 \eta=(p_\tau+{\bf1}_{d=1}p_t)\bmod T .
\end{equation}
Its Jacobian is invertible. The unique vanishing residue is
\((\eta,1,n\bmod T,0)\), and each further digit lifts uniquely.
\end{proof}

\begin{lemma}[Evaluation at the cyclic flag]\label{rev-mix-stationary}
On the physical domain of Proposition~\ref{rev-mix-reduced}, the
inner integral equals \(q^{-a}\) times the value at the inner critical
point if that point satisfies the three cuts
\[
  p_*-p_0\in T^JO,\qquad z_*-1\in T^bO,\qquad
  N(D'+C'X)-\det g'\in T^bO.
\]
Otherwise the integral vanishes. The outer integral equals
\(q^{-2(a-1)}\) times the value at its unique critical point,
provided this point meets the cuts.
\end{lemma}
\begin{proof}
The two orthogonality identities are
\[
 \int_{T^iO}\psi(T^{-e}s x)\,dx
   =q^{1/2-i}{\bf1}_{s\in T^{e+1-i}O},\qquad
 \sum_{u,v\in k^n} \alpha(v)\Psi(u^{\mathsf t}Bv)=q^n\alpha(0)
 \quad(B\in\GL_n(k)).
\]
The second holds for every integer \(n\ge1\) and arbitrary complex
weights \(\alpha(v)\).

For the inner integral take \(i=\lfloor a/2\rfloor+1\).
Field ratios are ordinary: \(i\ge b\) on the unramified fields,
and their \(E\)-depth is at least \(2i\ge a\).
Higher terms have depth \(2i\ge a+1\), so the character on each
cell is exactly its linear part \((S_p,S_z)\). The cuts are constant
on these cells.
Orthogonality retains gradient depth \(\lceil a/2\rceil\ge b\ge J\).
The Hensel isometry of Proposition~\ref{rev-mix-reduced} identifies
its preimage with the critical ball, on which all three cuts are constant.
If \(a=2l+1\), that ball has constant phase and volume \(q^{-a}\).
If \(a=2l\), its depth-\(l\) increments remain ordinary since
\(l\ge b\) and \(2l=a\). The critical linear part vanishes, and
the trace bounds eliminate the logarithmic quadratic terms.
The remaining residue is \(A_1i_1^2+B_1i_1i_2\), \(B_1\ne0\).
There is no \(i_2^2\) term: the second column of
\(g_c\left(\begin{smallmatrix}z&p(z-1)\\0&1\end{smallmatrix}\right)n(q_0)\)
is constant modulo \(T\) as a series in \(z\) for \(p\in TO\),
and the other \(z\)-dependent summands of \(f\) have positive depth.
The residue identity, summed first over \(i_2\), gives
\(q\,q^{1-2(l+1)}=q^{-a}\).

For the outer integral put \(l=\lfloor a/2\rfloor\),
\(j=\lceil a/2\rceil\). Its cuts are constant on depth-\(l\) cells:
\(s_0\le l\), \(J\le b\le l+1\), and the inner critical section,
\(p_0\), and norm defect change by depth at least \(l+1\).
Their increment coefficients lie in \(TO\); for \(p_0\) use the
formula at \(B_0=0\), and for the norm defect use
\(D'\equiv W^2\), \(\det g'\equiv W^4\).
At depth \(j\) the field ratios are ordinary since \(j\ge b\),
\(2j\ge a\). Quadratic errors are invisible at frequency \(T^{1-a}\),
also for \(E_o\), since \(T^{-1}\Tr(XO_E)\subset O\).
Orthogonality retains \(\Omega\in(T^lO)^4\), precisely the critical
cell by \eqref{rev-mix-outergrad}.
For \(a=2l\) its phase is constant and its volume is
\(q^{2-4l}=q^{-2(a-1)}\).

For \(a=2l+1\), fix the depth-\(l\) digits \((e_1,e_2)\) of
\((c,W)\), centred at the exact critical point.
The residues of \(L_o,K_o,E_o\) are constant in the \(U,V\) directions,
so those increments have unramified depth \(l+1\ge b\)
and \(E\)-depth at least \(2l+1=a\).
Their quadratic terms in \(U,V\) vanish: the positive-degree field-ratio
coefficients lie in \(TO_L,TO_K,\pp_E\), respectively,
\(T^{-1}\Tr(X\pp_E)\subset TO\), and
\eqref{rev-mix-outerphase} gives the same vanishing for the additive part.
Higher terms have depth \(3l>2l\), including \(a=3\).
By \eqref{rev-mix-outergrad}, the \(U,V\) digits contribute
\(\Psi(i_1e_1+i_2e_2)\).
The residue identity removes every nonzero \((e_1,e_2)\), regardless
of its character value, and gives
\(q^2q^{2-4(l+1)}=q^{-2(a-1)}\) times the original critical value.
\end{proof}

\begin{proof}[Proof of Theorem~\ref{rev-mix-theorem}]
We prove \(q^{3a+m+2h_0}M=1\) for the mixed period and Haar
normalization of Proposition~\ref{rev-mix-canonical}.
It remains to evaluate the characters at the critical point.
We identify it with the original cyclic flag of
Proposition~\ref{rev-mix-canonical}. At the flag
\[
\begin{gathered}
 \varphi=R=n+T^dp_\tau H+T^{2d-1}H^2,\quad
 u_1=0,\quad u_2=T^h,\\
 u_*=u_3=T^dp_\tau+T^{2d-1}b_4,\qquad W_*=\rho(R)_4 .
\end{gathered}
\]
Here \(c=w=z=1,\ V=B_0={z_4}=A_0=z_3=0\).
The third row of the normalized quartic argument after matching its
last row equals \(T^{-d}e_4^*M_{A+p_E}\); hence its fourth entry is
\(y_4^*=b_4+T^{1-d}p_\tau\). In particular \(T^d y_4^*=q_0+p_E\).
Restoring this last entry in the quadratic matrix gives
\(g_0n(T^d y_4^*)=n(b_1)M_{B_E}\), where \(b_1=A_{11}=0\) in our
type basis. Conjugating the multiplication matrices by \(n(p_E)\)
implements \(X\mapsto\bar X\). Thus
\[
                   g'=g_0 n(q_0)=n(b_1+p_E)M_{\bar B_E}.
\]
This holds also for \(p_E=0\). Lemma~\ref{rev-mix-indicator} now
has \(r_g=1,\ e_z=\bar B_E\); the norm cut holds. The two remaining
cuts hold since \(B_0=0,z=1\). The outer point is
\((U,c,W,V)=(u_*/T^d,1,W_*,0)\), with the vanishing residue
in \eqref{rev-mix-outergrad}.

For a character on a local field, its ordinary coefficient determines the linear term of its ratio on sufficiently deep increments.  We apply this criterion to every digit before the inner critical substitution. Write \(\beta_{ij}\) for the two-by-two blocks of
the multiplication matrix \(T^{-m}M_H\). In the raw variables
\((K_1,Y)\) at \((I,0)\) the quartic logarithmic differential,
in the scale \(\psi\), is
\(\tr(\beta_{11}\,dK_1+\beta_{21}\,dY)\).
Indeed in the Gauss decomposition used in
Lemma~\ref{rev-mix-chart}, remove the central left unipotent and
right field multiplier at the flag. The trace against \(T^{-m}M_H\)
on the upper unipotent is the Whittaker linear form by the
Hessenberg matrix. On the \(K\)-block it is
\(T^{-m}\Tr(t\,d\gamma)\); on the ordinary group
it is the defining trace, and on the field multiplier its value is
\(-T^{-m}\Tr(H\,d\varphi/\varphi)\).
Since \(M_R\) commutes with \(M_H\), the three contributions sum to
\(\tr(\beta_{11}\,dK_1+\beta_{21}\,dY)\). The norm adjustment has the same tangent at
\(v={z_4}=0\): its added field direction is proportional to
\(\bar t\), with \(\Tr_{K/F}(t\bar t)=0\).

In the type basis one has
\[
 \beta_{11}=T^{-m}M_t,\qquad \beta_{21}=T^{-h_0}E_{12},
 \qquad
 \Delta^{-1}T^{-a}M_X\Delta=\beta_{11}+T^{-h_0} C_* E_{12}.
\]
For the last identity evaluate \(e_*=T^{-D}(H^2+p_tH+n_t)\)
under the central map \(Z_*\). In the basis \((1,X/T^d)\),
\(C_*e_1=T^{-D}(n_t+T^{1-2d}n,\ p_t+T^{1-d}p_\tau)^{\mathsf t}\).
Substitution verifies both columns. In characteristic two these
three block identities make the raw quadratic tangent
\(T^{-a}\tr(\Delta^{-1}M_X\Delta\,dK_1)\) cancel
the quartic tangent and the Jacquet tangent
\(-T^{-h_0}(dK_1C_*+dY)_{21}\).

For the reduced test compare its tangent with the raw one on the
six-dimensional slice \(y_4=y_4^*,z_3=0\). Near the centre use
the exact identity
\[
 g'=n(\eta')M_{e_z}\diag(r',1),\qquad
 \eta'=B'/D'+n_E v_g,\qquad r'=\det(g')/N(e_z).
\]
It follows either from the row computation in
Lemma~\ref{rev-mix-indicator} or by multiplication.
At the flag \(r'=1\). The one-form of
\(\vartheta_\tau(e_z)\psi_a(\eta')\), in the scale \(\psi_a\), is
\(\tr(M_X g'^{-1}dg')\): the unipotent coefficient is
\(\tr(M_XE_{12})=1\), the field multiplier commutes
with \(M_X\), and \(\tr(M_X E_{11})=0\).
The determinant character adds \(p_E\,d\log\det g'\). This changes
the coefficient to \(M_X+p_E I=n(p_E)M_X n(p_E)^{-1}\), the pullback
from the raw test at \(g'n(p_E)\). The central \(c\)-variation adds
the same \(p_E\,dc/c\) on either side. The remaining factors agree
on this slice by Lemma~\ref{rev-mix-chart} up to the constant
\(\psi(T^{-m}y_4^*)\) and the norm adjustment already checked.
The slice remains regular at \(u_3=0\), since
\(A_0(z)=A_0(1)+T^h n_c(z^{-1}-1)/(q_3-Ut_x)\).
Thus the reduced six-variable form vanishes exactly at the flag.
Uniqueness in Proposition~\ref{rev-mix-reduced} identifies both
its inner and outer variables with the corresponding critical sections.

At this flag the determinant character times the projected field
value is \(\lambda_\sigma(B_E)\): use
\(B_E\bar B_E=N(B_E)\) and the central restriction of \(\vartheta_\tau\).
The projected additive test value relative to the raw value is
\(\psi_a(p_E-q_0)=\psi(T^{-m}y_4^*)\), which restores exactly
the constant removed from the raw source. The three raw additive
arguments cancel by Proposition~\ref{rev-mix-canonical}.
The field values \(\Gamma(R)^{-1}\lambda_\sigma(B_E)\)
cancel \(C_{\rm end}\). By Lemma~\ref{rev-mix-stationary} the two
stationary measure factors are \(q^{-a}\) and \(q^{-2(a-1)}\).
Substitution of the measure factor of
Proposition~\ref{rev-mix-reduced} and \(v_F(\det P)=2a+5d+2D-2\)
gives \(M=q^{-3a-m-2h_0}\). Proposition~\ref{rev-mix-canonical}
now gives the stated factor, including its endpoint characters.
\end{proof}

\subsection{Higher ramified tests for an unramified quartic inducing field}
\label{rev-unr-section}

Let \(L/F\) be unramified of degree four, let \(\Gamma\) be a regular
quasi-character of \(L^\times\), and let \(\pi_\Gamma\) be its quartic
type. Its extended field character is
\(\Xi_\pi=\unr_L(-1)\Gamma\).
Write \(\Sigma_\Gamma=\Ind_{W_L}^{W_F}\Gamma\).
Write \(\psi_i(x)=\psi_F(T^{-i}x)\) for the shifts of the logarithmic additive character \(\psi_F\). For a finite
extension, an expression \(N(y)\) means the determinant of multiplication
by \(y\), including in an inseparable type field. An unramified base
change of a representation in this section is taken only in rank two.

\subsubsection{The arithmetic factor and the dual integral}

\begin{proposition}\label{rev-unr-arithmetic}
Let \(\tau\) be a scalar-twist-minimal quadratic supercuspidal of odd
Swan conductor greater than \(2\Sw(\Gamma)\).
Write \(\rho_\tau=\rec_{2,F}(\tau)\). Its tensor product
with \(\Sigma_\Gamma\) has Swan conductor \(4\Sw(\tau)\)
and trivial Euler factor in both dualities. If \(\beta\) and \(\lambda\)
are the ordinary coefficient and character of the type of
\(\tau\), and \(H\) is an ordinary coefficient of \(\Gamma\), then
\begin{equation}\label{rev-unr-arithmetic-ratio}
 \frac{\eps_F(s,\Sigma_\Gamma\otimes\rho_\tau,\psi_F)}
      {\eps_F(s,\rho_\tau,\psi_F)^4}
 =
 -\Gamma\bigl(N_{EL/L}(H+\beta)\bigr)^{-1}
  \lambda\bigl(N_{EL/E}(1+H/\beta)\bigr)^{-1},
 \qquad E=F[\beta].
\end{equation}
\end{proposition}

\begin{proof}
Put \(2a-1=\Sw(\tau)\), \(m=\Sw(\Gamma)\),
and \(X=T^a\beta\). The element \(X\) is a prime element of \(E\).
The rank-two unramified lifting theorem gives coefficient \(\beta\)
over \(L\) and field character
\[
 \lambda_L=\unr_{EL}(-1)
                      (\lambda\circ N_{EL/E}).
\]
The restriction of \(\rho_\tau\) is irreducible. Indeed it has break
\(a-\tfrac12\), whereas a one-dimensional constituent has integral
break. Twisting this restriction by \(\Gamma\) leaves its break
unchanged. This also proves the assertions about Swan conductor and
Euler factors by unramified induction.

The determinant expansion used in the rank-two
integral is valid on the entire inducing subgroup. In the basis
\((1,X)\) let \(\frP\) be the radical of the hereditary order
of period two. For \(Y\in\frP^a\),
\(\tr Y\in T^{\lceil a/2\rceil}\OO_L\) and
\(\det Y\in T^a\OO_L\). Since \(a>m\), the trace is in the
ordinary range of \(\Gamma\) and the determinant term is invisible.
The twisted ordinary coefficient is thus \(\beta+H\) and the twisted field character is \(\lambda_L(\Gamma\circ N_{EL/L})\).
In the one-coset rank-two Godement--Jacquet formula the additive
terms differ by \(\tr(H I_2)=0\). The quotient is
\(\Gamma(N_{EL/L}(\beta+H))^{-1}\lambda_L(1+H/\beta)^{-1}\).
The second argument is principal and therefore its unramified
correction is one.

For the unramified quartic extension the squared induction constant
is one. The product formula for its four unramified characters at
Swan conductor \(2a-1\) gives
\(\eps_L(s,\rho_\tau|_{W_L},\psi_F\circ\Tr_{L/F})
=-\eps_F(s,\rho_\tau,\psi_F)^4\).
This proves \eqref{rev-unr-arithmetic-ratio}.
\end{proof}

Write \(N_j\) for the upper unitriangular subgroup of \(\GL_j(F)\) and \(\mathsf K_i^{(j)}=1+T^iM_j(\OO_F)\) for \(i\ge1\).

\begin{lemma}\label{rev-unr-polynomial-lemma}
Let \(A\) and \(X\) be cyclic linear operators of dimensions four
and two, with characteristic polynomials \(\Phi\) and \(g\). Suppose
that \(g(A)\) and \(\Phi(X)\) are invertible. In a basis formed by
the two successive \(g\)-remainders of the powers of \(A\), the
open-cell representative normalizing the two polynomial multipliers
is upper unipotent, has trivial generic character, and transports
the complete block trace to \(X\).
\end{lemma}
\begin{proof}
Write \(g(Z)=Z^2+pZ+n\) and divide the monic polynomial \(\Phi\)
in characteristic two as
\[
 \Phi=g^2+(a_0+a_1Z)g+b_0+b_1Z .
\]
Take a vector identifying the quartic space with \(F[Z]/(\Phi)\)
and let \(\delta\in F^\times\). We use the ordered basis
\((1,A,R,AR)\), \(R=g(A)/\delta\); in the quadratic space use
\((1,X)\). Write \(B=\Phi(X)/\delta^2\) and
\(P(g_2)=\left(\begin{smallmatrix}0&I\\g_2&0\end{smallmatrix}\right)\).
For \(V=I+a_1E_{12}\) and
\[
 J=\begin{pmatrix}
 a_0&a_1a_0+a_1n+b_1\\
 a_1&a_0+a_1p+a_1^2
 \end{pmatrix},
\]
the two multiplication identities are
\begin{equation}\label{rev-unr-polynomial}
 M_R=\begin{pmatrix}0&M_B V\\I&J/\delta\end{pmatrix},\qquad
 U=P(M_B^{-1})M_R=\begin{pmatrix}I&J/\delta\\0&V\end{pmatrix}.
\end{equation}
Indeed, \(A^2=\delta R+pA+n\) and
\(\delta^2 R^2=\delta(a_0+a_1A)R+b_0+b_1A\) determine its four
columns. The adjacent coefficients of \(M_A\) in this basis are
\(1,\delta,1\), and its upper-left block is \(G=M_X\). Hence
\begin{equation}\label{rev-unr-generic}
 \psi^\delta(n_4)=
 \psi_a(n_{12}+\delta n_{23}+n_{34}),\qquad \psi^\delta(U)=1 .
\end{equation}
Since \(M_A\) commutes with \(M_R\), the lower-right block of
\(UM_AU^{-1}\) is \(M_B^{-1}GM_B=G\).
Consequently, for every \(Y\in M_2(F)\),
\begin{equation}\label{rev-unr-block-trace}
 \tr\bigl(M_A U^{-1}\diag(0,Y)U\bigr)
                   =\tr(GY).
\end{equation}
Only the division of two monic polynomials is used here, so the
lemma also applies to the nilpotent reference \(\Phi(Z)=Z^4\).
For a dominant ramified test take \(\delta=T\); then \(R,B\) are
units and \(a_1\in T\OO_F,\ a_0,b_1\in T^2\OO_F\).
For the integral companion with unit constant term take \(\delta=1\).
\end{proof}

\begin{lemma}\label{rev-unr-column}
In the polynomial basis attached to a dominant ramified quadratic
coefficient, the column in the dual rank-four by rank-two integral
has self-dual volume \(q^2\) at odd \(a\) and \(q^3\) at even \(a\).
On the column support its right translation has value one.
\end{lemma}

\begin{proof}
With the notation of Proposition~\ref{rev-unr-arithmetic} set
\(A=T^aH\), \(g(Z)=N_{E/F}(Z-X)\), and
\(\Phi(Z)=N_{L/F}(Z-A)\). A primitive \(H\) is always available in its ordinary coset.
Indeed integral increments preserve the character on its ordinary
principal-unit group. Since the only proper intermediate fields of
the unramified quartic extension are \(F\) and \(K\), its coset
contains an element outside \(K\). For a quadratic leading digit one
can choose \(H\) more specifically by taking ordinary coefficients
of the successive norm characters in the proof of
Theorem~\ref{thm:odd-nonmatching-quadratic}. Put \(R=g(A)/T\) and
\(B=\Phi(X)/T^2\), both units. In the quartic basis
\((1,A,R,AR)\) the generic character is
\(\psi_a(n_{12}+Tn_{23}+n_{34})\), where
\(\psi_a(x)=\psi_F(T^{-a}x)\).
Put \(b=\lfloor a/2\rfloor+1\), \(\ell=\lceil a/2\rceil\), and
\(r=(0,1)\).

We detail the projection for both parities. Write
\(\Gamma=\Gamma_0(\chi\circ N_{L/F})\) by cancelling successive
ground leading residues using the trace on each positive grade.
Thus \(\Sw\chi\le m\) and \(\Gamma_0\) has depth \(m_0\le m\)
with non-ground leading residue or depth zero. Start with
Lemma~\ref{lem:integral-unramified-companion-vector} for
\(\Gamma_0\) and a cyclic ordinary coefficient \(H_0\).
At depth zero use the inflated finite Whittaker vector and any
integral \(H_0\) of primitive reduction. In the power basis pass
from \(T^{m_0}H_0\) to \(T^aH_0\) by successive weights
\(0,a-m_0,2(a-m_0),3(a-m_0)\). The Gauss argument of
Lemma~\ref{lem:weighted-quartic-ordinary-vector} works at depth
\(b\) also for even \(a\), since the lower factor goes into the
ordinary group at depth \(\lfloor m_0/2\rfloor+1\) and \(2b>a\).
Twisting by \(\chi\circ\det\) adds the scalar \(T^a C_\chi\)
to the companion in the trace law for \(\psi_a\), where \(C_\chi\)
is ordinary for \(\chi\). The change to the power basis of
\(T^a(H_0+C_\chi)\) is upper unitriangular and integral.

Any other ordinary \(H\) differs from \(H_0+C_\chi\) by an
element of \(T^{-\lfloor m/2\rfloor}\OO_L\) by unramified
trace duality. The two scaled companion matrices therefore
agree modulo \(T^\ell\), since their polynomial coefficients
do. The ordinary right laws on \(\mathsf K_b^{(4)}\) coincide.
Here we first group the unscaled basis as
\((1,A,g(A),Ag(A))\). This change is upper unitriangular
as in Lemma~\ref{lem:companion-vector-independence}.
On the quadratic side the inducing vector is already ordinary
on \(\mathsf K_b^{(2)}\subset1+\frP_E^a\).
For each vector the further generic probability projection on
\(N_i\cap\mathsf K_\ell^{(i)}\) preserves the ordinary law
because \(b+\ell=a+1\), and preserves value one by left
equivariance. Finally dividing the last two quartic basis
vectors by \(T\) takes lower left blocks of depth \(b\)
to depth \(b+1\) and upper right blocks of depth \(\ell\)
to depth \(\ell-1\).

In the dual chart the argument is
\[
 x(g_2,c)=
 \begin{pmatrix}0&I_2\\g_2&0\end{pmatrix}
 \begin{pmatrix}I_2&c r\\0&I_2\end{pmatrix},
 \qquad c\in F^2 .
\]
The bottom-left ordinary block ranges through
\(T^{b+1}M_2(\OO_F)\). For such a block \(D\) with second row zero, use the block
conjugation from Lemma~\ref{lem:adjacent-ramified-column}. It gives
left generic value \(\psi_a((Dc)_1)\) and right ordinary value one:
the upper-right block of multiplication by \(A\) is \(TM_Be_1r\)
and \(rD=0\). Only polynomial division and the lattice depth \(b+1\) enter the support calculation, so the conclusion holds in both parities.
By the annihilator for \(\psi_a\) this forces
\(c\in T^{a-b}\OO_F^2=T^{\ell-1}\OO_F^2\).
Conversely the column unipotent on this lattice is in the projected
upper subgroup. Its entries are in roots \((1,4)\) and \((2,4)\),
so its character is one. Since
\(\vol_{\psi_a}(\OO_F)=q^{(a+1)/2}\), its
volume is \(q^{a+3-2\ell}\), as asserted. Allowing both rows of
\(D\) at \(c=0\) also yields the necessary congruence
\[
                    g_2^{-1}e_1\equiv M_Be_1
                               \pmod {T^{\ell-2}\OO_F^2}.
\]
\end{proof}

\begin{proposition}\label{rev-unr-jpss-transport}
For a dominant ramified test the following two integrals have the
same normalization for every cyclic choice of ordinary coefficients.
Let \(W,W_\tau\) be the quartic and quadratic Whittaker vectors of
value one at the identity, projected onto their ordinary and upper
characters in the unscaled polynomial basis of
Lemma~\ref{rev-unr-polynomial-lemma}. With \(r=(0,1)\) put
\begin{equation}\label{rev-unr-jpss}
\begin{aligned}
 I_s(V)&=\int_{N_2\backslash\GL_2(F)}
       V(\diag(g,I_2))W_\tau(g)|\det g|^{s-1}\,d\dot g,\\
 J_s(V)&=\int_{N_2\backslash\GL_2(F)}\int_{F^2}
 V\!\left(P(g)\begin{pmatrix}I_2&c r\\0&I_2\end{pmatrix}\right)
 W_\tau(g)|\det g|^s\,dc\,d\dot g .
\end{aligned}
\end{equation}
Here \(dc\) is self-dual for \(\psi_a\) and the same quotient measure
is used twice. We use \(A=T^aH,\ X=T^a\beta\) and set
\(R=T^{-1}N_{EL/L}(A+X),\ B=T^{-2}N_{EL/E}(A+X)\).
In the scaled basis \((1,A,R,AR)\) of
Lemma~\ref{rev-unr-polynomial-lemma}, put
\(W^\circ(x)=W(S^{-1}xS)\), \(S=\diag(I_2,TI_2)\).
The required equality of epsilon factors is equivalent to the
single normalized period
\begin{equation}\label{rev-unr-dual-target}
 J_s(W^\circ)=
 I_s(W)\,\Xi_\pi(R)^{-1}\lambda(B)^{-1}.
\end{equation}
\end{proposition}

\begin{proof}
In the unscaled basis the quartic right upper character on
\(N_4\cap \mathsf K_\ell^{(4)}\) implies \(r g\equiv r\bmod T^b\) on
the support of the first integral: conjugate its upper-right
unipotents with first column an arbitrary element of
\(T^\ell\OO_F^2\). The second part of
Lemma~\ref{rev-unr-determinant} gives \(g\in N_2\mathsf K_\ell^{(2)}\).
For even \(a=2i\), represent its final digit by \(I+T^iY\).
Then \(rY=0\) modulo \(T\). Comparing the commutator with
\(I+T^it E_{12}\) in the quadratic vector for all \(t\in k\)
forces \(y_{11}+y_{22}+\bar p_Xy_{21}=0\) on that digit. Thus
only the upper entry survives, and it is removed in the quotient.
For odd \(a\), \(\ell=b\). On the common support the two ordinary
characters cancel because the upper-left quartic block is \(G\).
Since \(S\) commutes with \(\diag(g,I_2)\), we get
\begin{equation}\label{rev-unr-original}
 I_s(W^\circ)=I_s(W)=
 \vol\bigl((N_2\cap \mathsf K_b^{(2)})\backslash \mathsf K_b^{(2)}\bigr).
\end{equation}

Direct block multiplication yields
\begin{equation}\label{rev-unr-basis-transport}
 S\,P(g)\begin{pmatrix}I&c r\\0&I\end{pmatrix}S^{-1}
 =T^{-1}P(T^2g)\begin{pmatrix}I&T^{-1}c r\\0&I\end{pmatrix}.
\end{equation}
Translation of \(g\) by a central scalar preserves \(d\dot g\),
whereas \(c\mapsto T^{-1}c\) contributes \(q^{-2}\) in the
substituted integral. Therefore
\begin{equation}\label{rev-unr-integral-transport}
 J_s(W)=\omega_\pi(T)^{-1}\omega_\tau(T)^{-2}
                 q^{-4(1/2-s)}J_s(W^\circ).
\end{equation}
The Jacquet--Piatetski-Shapiro--Shalika equation gives
\(\eps(s,\pi\times\tau,\psi_a)=J_s(W)/I_s(W)\).
Changing to \(\psi_F\) multiplies this by
\(\omega_\pi(T)^{2a}\omega_\tau(T)^{4a}q^{8a(1/2-s)}\).
Finally \(R=T^{2a-1}N_{EL/L}(\beta+H)\) and
\(B=T^{4a-2}N_{EL/E}(\beta+H)\).
Substituting these identities and the one-coset standard factor for
\(\tau\) in \eqref{rev-unr-arithmetic-ratio} gives exactly
\eqref{rev-unr-dual-target}. The fourth power of the quadratic
ordinary additive phase is one.
\end{proof}

\begin{lemma}[Field-unit form of the dual integral at odd test level]
\label{rev-unr-finite-field-units}
Suppose the dominant minimal test has \(a=2j+1\ge5\).
With the vectors and measures of Proposition~\ref{rev-unr-jpss-transport},
\[
 \frac{J_s(W^\circ)}{I_s(W)}
 =q^2\lambda(B)^{-1}
   \sum_{u\in(1+T^{j-1}\OO_E)/(1+T^{j+1}\OO_E)}
        \lambda(u)\,W^\circ\!\left(P(M_{B^{-1}u})\right).
\]
\end{lemma}
\begin{proof}
The quadratic inducing group is \(E^\times \mathsf K_{j+1}^{(2)}\):
the extra lower digit in the hereditary radical power is supplied
by \(1+T^jzX\). On the left quotient the quadratic type vector is
therefore supported on field representatives times \(\mathsf K_{j+1}^{(2)}\);
the two ordinary right characters cancel there.
Lemma~\ref{rev-unr-column} gives a column factor \(q^2\) and the
condition \(e^{-1}\equiv B\bmod T^{j-1}\OO_E\). Since
\(j-1\ge1\), these field elements are units. Their residues range
over precisely the displayed quotient on writing \(e=B^{-1}u\).
Indeed \(E^\times\cap N_2\mathsf K_{j+1}^{(2)}=1+T^{j+1}\OO_E\)
by the bottom-row formula for \(M_e\) in the basis \((1,X)\).
Every term has measure \eqref{rev-unr-original}, because
multiplication by a field unit preserves the integral lattice.
The test value at \(e=B^{-1}u\) is \(\lambda(B)^{-1}\lambda(u)\).
Dividing by \(I_s(W)\) from \eqref{rev-unr-original} leaves the stated sum.
\end{proof}

\subsubsection{Quartic vectors at the endpoints of the filtration}

\begin{lemma}\label{rev-unr-native-vectors}
The source vector in the mixed-period calculation has the following
endpoint realizations. At primitive quartic leading residue its
mirabolic restriction is supported on \(N_4 A_b\); at depth zero it
is supported on \(N_4 A_1\). At quadratic leading residue with a
regular residual tame character it is supported on \(N_4B_1A_b\).
Here \(b=\lfloor m/2\rfloor+1\),
\(A_i=1+T^i\End_{\OO_F}(\OO_L)\), and
\(B_i\) is its subgroup of \(K\)-linear elements, with \(K/F\)
unramified quadratic. These supports are intersected with the
mirabolic. On each the coefficient is the generic character times
the prescribed simple character, and scalar multiples of principal
field units retain their field value.
\end{lemma}

\begin{proof}
We retain the notation of \S\ref{rev-mix-main}, writing \(H_0=T^mH\)
for the integral quartic generator. At primitive reduction put
\(D=0,\ h_0=m\), take \(t\) in \(K\) with quadratic reduction and
put \(e_*=H_0^2+p_tH_0+n_t\). The four elements
\(1,H_0,e_*,H_0e_*\) form an integral basis by triangular change
from powers. For odd \(m\) the inducing type is a character on
\(L^\times A_b\). At even \(m=2i>0\) the middle commutator space
is \(M_4(k)/k_4\). The six strict upper directions are isotropic
because \(M_{H_0}\) is Hessenberg. They meet \(k_4\) trivially,
so their image is Lagrangian. Project the Heisenberg space onto
the corresponding Whittaker weight. For a mirabolic group element
the last-row multiplication pairing first removes the field unit
modulo \(A_i\). A nonzero middle coefficient then has digit in
the sum of the strict upper matrices and \(k_4\). The last row
forces the field summand to be zero. This gives the stated support
and the ordinary character on \(A_b\). In the top-left quadratic
block, multiplication by \(H_0\) is \(M_t\); thus the value on
\(\diag(M_\gamma,I_2)\) for
\(\gamma\in 1+T^b\OO_K\) is
\(\psi_F(\Tr_{K/F}(T^{-m}t(\gamma-1)))\).
The source calculation depends only on this principal-unit restriction and is therefore independent of the chosen extension to \(K^\times\).

At depth zero take the normalized Bessel coefficient of the finite
cuspidal representation of \(\GL_4(k)\). On the finite
mirabolic it vanishes outside the upper unipotent and equals its
Whittaker character there. Indeed decompose by characters of the
last-column radical. The zero orbit would give invariants for a
proper parabolic radical, and the Levi is transitive on the nonzero
orbit. At each succeeding step the trivial orbit would give
invariants for the whole rectangular radical at that cut.
Indeed the already prescribed characters on later columns are
trivial above their immediate superdiagonal, so they kill the
rest of this rectangle. Cuspidality again excludes this orbit.
Transitivity on the nonzero orbit at each step therefore leaves
the unique Whittaker line. Thus the restriction is induced from the generic
character of the upper unipotent. Its vector supported on that
subgroup gives the claimed coefficient. Inflation proves the claim.

In the remaining case write
\(\Gamma=\lambda(\xi\circ N_{L/K})\) with \(\lambda\) tame regular
over \(K\). Choose \(H_0=t+T^m c\) with \(\bar c\) generating
\(k_4/k_2\), so \(D=m,\ h_0=0\) and
\(e_*=c(p_t+T^m c)\). In this basis and the split \(K\)-basis
the change of lattice coordinates is the identity modulo \(T^m\).
The simple and Heisenberg groups are \(B_1A_b\) and \(B_1A_\ell\),
where \(\ell=\lceil m/2\rceil\). On \(B_1\) the simple character is
\(\xi\circ\det_K\). The finite factor is the cuspidal representation
of \(\GL_2(k_2)\) with the specified tame orbit.

Consider a split upper \(K\)-root \(u(z)\), \(z\in\OO_K\).
For \(m=2i\) the Heisenberg commutator space is
\(\End_k(k_2^2)/\End_{k_2}(k_2^2)\),
of dimension eight. The upper cross block at depth \(i\) has
two-dimensional isotropic image, with trivial weight. Its fixed
space has dimension \(q^2\), and the two diagonal blocks act there
by the irreducible Heisenberg representation of a four-dimensional
symplectic quotient. Conjugation by \(u(z)\) changes these blocks
only by a fixed upper block. Hence \(u(z)\) acts by a scalar on this
space. The same conclusion holds in the one-dimensional space for
odd \(m\). The diagonal torus rescales \(z\) by any element of
\(\OO_K^\times\). Choosing a unit \(\alpha\) with
\(\alpha-1\) a unit shows that this scalar character is trivial.
Passing to the lift of the root changes the ordinary exponent
by the trace with \(\bar t\) of a difference
\(D_1-u(z)^{-1}D_1u(z)\), which vanishes. Thus the upper root
acts on the projected finite factor by its Whittaker character.

On the mirabolic the last row is the coefficient-of-\(t\) functional
on the last \(K\)-coordinate. Nondegeneracy of the multiplication
pairing forces the residual \(K\)-linear block to have last row
\((0,1)\). In its mirabolic the finite Bessel coefficient vanishes off the unipotent. Removing this
upper lift leaves the Heisenberg coefficient. At even \(m=2i\) the four projected upper
directions form a Lagrangian. A surviving level-\(i\) digit
therefore belongs to the sum of the strictly upper matrices
and \(M_2(k_2)\). The last row forces only the bottom
\(k_2\)-row of the latter summand to vanish, by the same
multiplication pairing. Its first row lifts in \(B_i\subset B_1\).
Removing the upper digit leaves \(B_1A_b\), with the prescribed
simple character. At odd \(m\) there is no intervening digit.
This gives exactly \(N_4B_1A_b\) on the mirabolic. This proves all the claimed values.
\end{proof}

\begin{proposition}\label{rev-unr-remaining-minimal}
For a regular unramified quartic source with primitive leading
residue, with quadratic leading residue and regular residual tame
character, or of depth zero, the factor against a scalar-minimal
ramified quadratic test above its break is
\eqref{rev-unr-arithmetic-ratio}, multiplied by
\(\eps_F(s,\rho_\tau,\psi_F)^4\).
\end{proposition}

\begin{proof}
We evaluate the two integrals on the alternating lattice
chain of the test. This gives the same calculation at \(a=1,2\)
and at the adjacent break \(a=m+1\). Use the notation of
Proposition~\ref{rev-unr-jpss-transport},
\(d=a-m\ge1,\ H_0=T^mH,\ A=T^dH_0,\ X=T^a\beta\).
At depth zero choose \(H_0\) with residue of degree four.
It is an ordinary coefficient on principal units. Take the
original quartic vector of Lemma~\ref{rev-unr-native-vectors}
in \(1,H_0,e_*,H_0e_*\), where
\[
 e_*=T^{-D}g_t(H_0),\qquad
 g_t(Z)=Z^2+p_tZ+n_t.
\]
Here \(D=0\) at primitive reduction or depth zero, and \(D=m\)
at quadratic reduction with tame residual character.
For two positive levels \(m>h_0>0\) the same calculation uses
\(D=m-h_0\) and the vector of Lemma~\ref{rev-mix-seed}.
The vector has value one at the identity and the ordinary
trace law on \(\mathsf K_b^{(4)}\), \(b=\lfloor m/2\rfloor+1\).
Its simple-root coefficients at \(\psi_F\) are
\(T^{-m}(1,T^D,1)\). In the tame residual case the middle
coefficient is supplied by the finite cuspidal vector.
These are vectors in the inducing space supported on its
identity coset in compact induction. Thus the scalar actions
on that space, in particular those of the ordinary group
and \(F^\times U_L^1\), are right actions on the entire
Whittaker function.
For the quadratic representation use its actual character-type
vector in \(1,X\), supported on
\(N_2 E^\times(1+\frP_2^a)\) with the opposite upper character
at \(\psi_a\).

For ranks two and four put \(w=(0,1)\) and \(w=(0,1,0,1)\)
respectively, and write
\[
 (\frP_i^u)_{\nu\mu}
   =T^{\lceil(u+w_\mu-w_\nu)/2\rceil}\OO_F,\qquad
 J_i=1+\frP_i^a \qquad(i=2,4).
\]
In rank two these are the ideals of the actual ramified chain.
In rank four first change to \(1,A,Z_*,AZ_*\), where
\(Z_*=T^{2d+D-1}e_*\). The exponents of the diagonal change are
\[
          0,\quad d,\quad 2d+D-1,\quad 3d+D-1 .
\]
Next replace \(Z_*\) by \(R=g_X(A)/T\). The difference is
\(u_0+u_1A\) with
\(u_0=n_X/T-T^{2d-1}n_t\) and
\(u_1=p_X/T-T^{d-1}p_t\), both integral.
Since \(A^2=T Z_*+T^dp_t A+T^{2d}n_t\), this last upper
unitriangular change preserves the alternating chain. In
particular its \(14\) and \(34\) entries lie in \(T\OO_F\).
The transported left character is \(\psi^T\) of
\eqref{rev-unr-generic}.

In these coordinates \(M_A\in\frP_4^1\). Indeed in
\(1,A,A^2/T,A^3/T\) its three subdiagonal entries are \(1,T,1\),
and the coefficient of degree \(4-i\) in \(\Phi_A\) belongs
to \(T^{id}\OO_F\). This basis and \(1,A,R,AR\) also differ
by an upper change preserving the chain. Consequently
\[
 \theta_4(k)=\psi_a(\tr(M_A(k-I))),\qquad
 \theta_2(k')=\psi_a(-\tr(M_X(k'-I)))
\]
are characters of \(J_4,J_2\), since products of two increments
paired with the frequency have grade at least \(2a+1\) and
trace in \(T^{a+1}\OO_F\).

The quartic projection to \(\theta_4\) by Haar probability
keeps the value one. To check this, undo the last upper
basis change and factor an element of \(J_4\) as upper
unipotent times lower triangular in \(J_4\). The pivots are
units and elimination preserves the entry bounds since
\(\frP_4^{2a}\subset\frP_4^a\). The lower factor reaches
\(\mathsf K_b^{(4)}\) after the diagonal change. Indeed
\(\lfloor a/2\rfloor\ge b\) except possibly when
\(a=m+1\) with \(m\) even. Then only strict lower positions
with \(w_\nu=1,w_\mu=0\) can lose a power, and each gains
at least one from the diagonal exponents. This includes
\(a=1,m=0\). The lower trace and upper generic character
therefore give \(\theta_4\) on the entire group by the
product bound. Also \(M_R=(M_A^2+p_XM_A+n_X I)/T\) preserves
the chain and is a unit there, since \(v_L(R)=0\).
It commutes with the frequency and normalizes the projector.
As \(R\in(n_X/T)U_L^1\), its scalar on the raw vector
is \(\Xi_\pi(R)=\Gamma(R)\), and survives projection.
Denote the resulting Whittaker function by \(W^\natural\).

Put \(i=\lfloor a/2\rfloor,\ l=\lceil a/2\rceil\) and
\(r_2=(0,1)\). In the direct integral conjugate through
\(\diag(g,I)\) the upper cross block \(C\in\frP_2^a\).
Its first column runs through
\(T^l\OO_F\oplus T^i\OO_F\). Comparison of the two
characters tests \(T r_2(g-I)Ce_1\) at \(\psi_a\),
so \(r_2(g-I)\) belongs to \(T^i\OO_F\oplus T^l\OO_F\).
On the test support write \(g=M_v k\) modulo \(N_2\),
\(k\in J_2\). Right multiplication by \(k^{-1}\)
preserves the row condition. The last row of \(M_v\) for
\(v=v_0+v_1X\) is \((v_1,v_0+p_Xv_1)\), forcing
\(v-1\in\pp_E^a\). Conversely the two ordinary characters
cancel on \(J_2\), by the first block \(M_X\) of \(M_A\).
Thus the direct integral is exactly
\(\vol((N_2\cap J_2)\backslash J_2)\).

In the dual use the lower-left block \(e_1u\), where
\(u\in T^l\OO_F\oplus T^{i+1}\OO_F\). Its ordinary trace
is zero because the upper-right frequency block is
\(T M_B e_1r_2\). As in Lemma~\ref{lem:adjacent-ramified-column},
conjugation through \(P(g)n_+(c r_2)\) gives the left phase
\(\psi_a(uc)\), independently of \(g\). Hence
\(c\in T^{i+1}\OO_F\oplus T^l\OO_F\).
This column acts trivially on the projected vector and has
self-dual volume \(q^{a+1-(i+1)-l}=1\).
With the column removed, the second row of an arbitrary
lower-left block runs over \(T^i\OO_F\oplus T^l\OO_F\).
It gives
\[
 g^{-1}e_1-M_Be_1\in
 T^l\OO_F\oplus T^i\OO_F=\pp_E^a .
\]
In \(g=M_vk\) this implies \(v^{-1}-B\in\pp_E^a\), by
multiplying by \(k\) and using \(B\in\OO_E^\times\).
Thus the dual cell is \(N_2M_B^{-1}J_2\).
It has the same quotient volume by right translation since
\(M_B\) normalizes \(J_2\). For \(g=M_B^{-1}k\) the right
increment in \(P(g)\) is \(\diag(k,I)\), with ordinary
character inverse to the test's. Finally
\(P(M_B^{-1})M_R\) is upper unipotent of character one by
\eqref{rev-unr-polynomial}--\eqref{rev-unr-generic}. We obtain
\[
 \frac{J_s(W^\natural)}{I_s(W^\natural)}
   =\Xi_\pi(R)^{-1}\lambda(B)^{-1}.
\]

The vector here was projected on the alternating chain.
To apply the functional equation use
\(W'(g)=W^\natural(SgS^{-1})\) with
\(S=\diag(I_2,TI_2)\). Its direct integral is unchanged.
Equations~\eqref{rev-unr-basis-transport} and
\eqref{rev-unr-integral-transport} apply to this pair of vectors,
so the last quotient gives, for \(r_\tau=2a-1\),
\[
 \eps_F(s,\pi\times\tau,\psi_F)=
 -\Gamma(T^{-r_\tau}R)^{-1}
  \lambda(T^{-2r_\tau}B)^{-1}q^{4r_\tau(1/2-s)} .
\]
Indeed \(\omega_\pi(T)=-\Gamma(T)\) and \(r_\tau\) is odd.
This is \eqref{rev-unr-arithmetic-ratio} times the fourth
power of the standard factor, as above. For the two positive
levels it also gives Theorem~\ref{rev-mix-theorem} directly.
The mixed-period route through Proposition~\ref{rev-mix-canonical},
Lemmas~\ref{rev-mix-indicator}, \ref{rev-mix-chart} and
\ref{rev-mix-line}, Proposition~\ref{rev-mix-reduced} and
Lemma~\ref{rev-mix-stationary} then supplies a second evaluation
in that range.
The distinction between the unit column volume here and the
factor \(q^2\) in \eqref{eq:adjacent-ramified-2} used for
Theorem~\ref{thm:adjacent-ramified-quadratic-test} comes from
the different right groups. The comparison in each case uses
its own nonzero direct integral. All arguments with \(E\)
use its ideal chain and the multiplication companion, also
when the quadratic polynomial is inseparable.
\end{proof}

At odd level \(a=2j+1\ge5\), Theorem~\ref{rev-mix-theorem}
and Proposition~\ref{rev-unr-remaining-minimal} give
\eqref{rev-unr-dual-target} for the dominant minimal tests.
Substitution into Lemma~\ref{rev-unr-finite-field-units} gives the
field-unit average
\[
 \sum_{u\in(1+T^{j-1}\OO_E)/(1+T^{j+1}\OO_E)}
       \lambda(u)\,W^\circ\!\left(P(M_{B^{-1}u})\right)
                 =q^{-2}\Xi_\pi(R)^{-1}.
\]

\subsubsection{A nilpotent companion and scalar twists}

\begin{lemma}\label{rev-unr-reference}
Suppose that the normalized integral companion of the quadratic test
is \(G=M_Z\) with unit determinant, at depth \(h>0\). Let \(A\)
be the companion of a quartic coefficient in its power basis, with
characteristic polynomial congruent to \(Y^4\bmod T\).
Use also the nilpotent companion \(A_*\) of \(Y^4\).
As in Proposition~\ref{rev-unr-jpss-transport}, normalize the
Whittaker seeds to have value one at the identity.
Suppose the quartic seeds in these bases have the ordinary right law on
the transported lower triangular subgroup of depth
\(\ell=\lceil h/2\rceil\), and the generic left law. Suppose the
quadratic Whittaker vector has value one and the ordinary and
upper right laws with coefficient \(G\) and character \(\psi_h^{-1}\)
on \(\mathsf K_{\lfloor h/2\rfloor+1}^{(2)}\) and
\(N_2\cap\mathsf K_\ell^{(2)}\), respectively.
Write \(R_i=g(A_i)\) in the grouped basis and
\(C_i=\Phi_i(G)\), for \(i=A,*\). Suppose the \(R_i^{-1}\)
act by scalars on the respective raw sources and
\(C_*C_A^{-1}\) acts by a scalar on the projected test.
The ratio of the two Rankin--Selberg gamma factors for
\(\psi_h\), in the order \(A,*\), is the ratio of the two
source scalars times the test scalar. It gives the epsilon ratio
when the Euler factors and their duals are one. Both the quotient
Haar measure and the even middle character agree.
\end{lemma}

\begin{proof}
Put \(g(Y)=\det(YI-G)\), and group the power vectors in each
source by the common upper triangular matrix \(Q\) with columns
\(1,Y,g(Y),Yg(Y)\). We use \(i=A,*\). Write
\(\widehat A_i=Q^{-1} A_i Q,\ R_i=Q^{-1}g(A_i)Q\),
\(C_i=\Phi_i(G)\), and \(U_i=P(C_i^{-1})R_i\), using the block matrix of
Lemma~\ref{rev-unr-polynomial-lemma}. All three matrices \(C_i,R_i,U_i\)
are invertible and integral, and the corresponding pairs for \(A,*\)
are congruent modulo \(T\). Set \(b=\lfloor h/2\rfloor+1\).
Project the sources onto the upper and ordinary character on
\((N_4\cap \mathsf K_\ell^{(4)})\mathsf K_b^{(4)}\). For \(z'\in \mathsf K_\ell^{(4)}\)
write \(Qz'Q^{-1}=u l\), upper unipotent times lower triangular,
both at depth \(\ell\). The raw value before projection is
\begin{equation}\label{rev-unr-middle}
 \psi_h\!\left(\tr(\widehat A_i(z'-I))-
                     \tr(A_i(u-I)(l-I))\right).
\end{equation}
Indeed add the two prescribed exponents on \(u\) and \(l\); their
product contributes exactly the subtracted trace. This proves that
projection retains value one at 1. For odd \(h\) the subtracted
trace is invisible. At even \(h\) its value depends on
\(\bar A_i\) and the first digit of \(z'-I\).

The unscaled version of Lemma~\ref{rev-unr-column} cuts the column
to \(T^\ell\OO_F^2\) and gives
\(g_2^{-1}e_1\equiv C_ie_1\bmod T^\ell\) in the dual integral.
These assertions follow from the same conjugation with \(D\) of
depth \(b\) and the block \(C_ie_1 r\), with \(\delta=1\).
By Lemma~\ref{rev-unr-determinant} we may therefore use
\(g_2={\varkappa} C_i^{-1}\), \({\varkappa}\in \mathsf K_\ell^{(2)}\), on the left quotient.
Conversely integration over this common set includes every nonzero
term. Right translation between the two such sets preserves
\(d\dot g_2\), and both determinants are units. The support and right-translation identity used in \eqref{rev-unr-original} identify the two original integrals.

At each term \(t\) of the source projector put
\[
 p_i=U_i^{-1}\diag(I_2,{\varkappa})U_i,\qquad
 y_i=R_i^{-1}tR_i .
\]
Then \(P({\varkappa} C_i^{-1})t=U_i p_i y_i R_i^{-1}\).
The first factor has trivial left generic character by
\eqref{rev-unr-generic}. Pull out the field action of
\(R_i^{-1}\). The arguments \(p_i y_i\) agree modulo \(K_{\ell+1}\)
between the two sources, so the second traces of
\eqref{rev-unr-middle} give equal characters in both parities.
In its first trace, the term from \(p_i-I\) is
\(\tr(G({\varkappa}-I))\) by \eqref{rev-unr-block-trace}.
The term from \(y_i-I\) cancels the projector character,
because \(R_i\) commutes with \(\widehat A_i\).
The product terms agree through depth \(2\ell\). Their remaining
difference has valuation \(2\ell+1>h\). Thus every integrand,
including the even refinement, agrees after extracting the ratio
of the two \(R_i^{-1}\)-actions and the right test multiplier
\(C_*C_A^{-1}\). This proves the assertion.
\end{proof}

\begin{proposition}\label{rev-unr-scalar-dominant}
Let \(\tau=\tau_0\otimes(\chi\circ\det)\), where \(\tau_0\)
is a minimal ramified quadratic test. If the break of \(\chi\)
exceeds those of both \(\tau_0\) and \(\pi_\Gamma\), then the
Rankin--Selberg and Weil factors agree. The assertion includes
quartic depth zero.
\end{proposition}

\begin{proof}
Write \(h=\Sw\chi,\ 2t_0-1=\Sw\tau_0\),
\(m=\Sw\Gamma\); thus \(h\ge t_0,\ h>m\). Let
\(C=\beta_0+C_\chi\) and
\(\lambda_c=\lambda_0(\chi\circ N_{E/F})\) on \(E^\times\), with
\(C_\chi\) an ordinary coefficient. The desired common ratio is
\begin{equation}\label{rev-unr-dominant-ratio}
 \frac{\eps_F(s,\pi_\Gamma\times\tau,\psi_F)}
      {\eps_F(s,\tau,\psi_F)^4}
 =
 \Xi_\pi(N_{EL/L}(H+C))^{-1}
 \lambda_c\!\left(N_{EL/E}(1+H/C)\right)^{-1}.
\end{equation}
Indeed \(Z=T^h C\) has unit norm, also at \(h=t_0\).
To obtain the test vector for Lemma~\ref{rev-unr-reference} start
with its type vector for \(Z_0=T^{t_0}\beta_0\) in
the basis \((1,Z_0)\), and write
\(Z=x+T^{h-t_0}Z_0,\ x=T^h C_\chi\in\OO_F^\times\).
The change to \((1,Z)\) is
\(\diag(1,T^{h-t_0})(I+xE_{12})\).
In these coordinates twist the raw type vector by \(\chi\circ\det\).
On \(\mathsf K_b^{(2)}\), \(b=\lfloor h/2\rfloor+1\), multiply upper and
lower triangular factors after applying the upper change of basis.
The lower factor remains in the ordinary group. The upper
trace is the generic upper entry; the scalar twist adds
\(x\tr({\varkappa}-I)\) under \(\psi_h\), since \(2b>h\).
Thus the raw Whittaker \emph{values} on \(\mathsf K_b^{(2)}\)
are the trace character with coefficient \(G=M_Z\). This is
enough to preserve value one under the ordinary probability projector.
The upper projector then preserves value one by left equivariance.
The resulting right eigenlaws are those of
Lemma~\ref{lem:quadratic-companion-projector}.

For the compact calculation we may assume that \(m=0\)
or that the leading residue of \(\Gamma\) lies outside \(k\).
Indeed cancel each ground leading residue by a norm twist as
in Lemma~\ref{rev-unr-column}. Transferring these twists to
the test leaves its scalar height \(h\) unchanged since \(m<h\).
This suffices for equality of the two factors. The arithmetic
ratio below applies to the original data as well.
For the reduced source choose \(Y=T^mH\) from the ordinary
coefficients of its successive characters as in the cited type
calculations, and let \(\mathcal R=\OO_F[Y]\). The power basis is
grouped into \((1,Y,g_t(Y),Yg_t(Y))\), where
\(g_t(Y)=T^De_*\) in the basis of Lemma~\ref{rev-unr-native-vectors}
or Lemma~\ref{rev-mix-seed}. Here \(D=0\) for primitive leading
residue or depth zero, and \(D=m-h_0\) otherwise. The grouped
basis has weights \((0,0,D,D)\) relative to the integral type basis. Factoring into upper and lower triangular matrices shows
that projection onto the ordinary character on
\(1+T^{b_m}\End_{\OO_F}(\mathcal R)\)
preserves the value at the identity, \(b_m=\lfloor m/2\rfloor+1\).
Indeed the weighted lower part stays in the ordinary subgroup,
the upper contributes its generic character, and their cross trace
has depth \(2b_m>m\). Multiplication by an element of
\(F^\times U_L^1\) preserving \(\mathcal R\) invertibly commutes
with \(Y\) and normalizes this projection, so its scalar survives.

We use in Lemma~\ref{rev-unr-reference} \(A=T^hH=T^{h-m}Y\).
The additional power-basis weights are
\(0,h-m,2(h-m),3(h-m)\). Thus the lower factor of depth \(\ell=\lceil h/2\rceil\ge b_m\)
has the required ordinary character. For the nilpotent reference
\(1\boxplus1\boxplus1\boxplus1\), take the normalized spherical
Whittaker function for \(\psi_F(T\,\cdot)\). Evaluate it at
\(D_*gD_*^{-1}\), with \(D_*\) diagonal of successive exponent
differences \(h+1\). This gives \(\psi_h\) on the simple roots.
Conjugation sends integral lower triangular matrices with unit
diagonal entries into the maximal compact subgroup. In particular
the lower factor acts trivially, as required for \(A_*\).
On writing
\(g_Z(W)=W^2+pW+n\),
\[
         g_Z(A)=n+pT^{h-m}Y+T^{2(h-m)}Y^2
                  \in n(1+T\mathcal R).
\]
Its inverse preserves \(\mathcal R\) and acts by the field
value above. On the test side
\(Z^4/\Phi_A(Z)\) lies in \(1+T\OO_F[Z]\). It commutes
with \(M_Z\) and preserves the test projector: conjugating an upper
element at depth \(\ell\) changes it only at depth \(\ell+1\ge b\).
The projector character is the trace with \(M_Z\) on this product
group since \(b+\ell>h\). Its right eigenvalue is therefore the field value \(\lambda_c(Z^4/\Phi_A(Z))\). For the reference \(D_*g_Z(A_*)D_*^{-1}\) is \(nI\) times a
first congruence element, so its inverse fixes the spherical vector.
Lemma~\ref{rev-unr-reference} and multiplicativity of the
principal-series reference give \eqref{rev-unr-dominant-ratio}
for the reduced source. Indeed
\(g_Z(A)=T^{2h}N_{EL/L}(C+H)\) and
\(\Phi_A(Z)/Z^4=N_{EL/E}(1+H/C)\).
The factor \(\Xi_\pi(T)^{-2h}=\omega_\pi(T^{-h})^2\)
is precisely the change of the ratio from \(\psi_F\) to \(\psi_h\).

For the Weil side we may use the original data. Put
\(\xi=\chi\circ N_{L/F}\), \(D=C_\chi\) and \(N=N_{EL/L}\).
By Theorem~\ref{thm:quadratic-unramified-unit-lift} the minimal
type over \(L\) has coefficient \(\beta_0\) and field character
\(\lambda_{0,L}=\unr_{EL}(-1)(\lambda_0\circ N_{EL/E})\).
Apply Lemma~\ref{lem:quadratic-high-scalar-gj} to this type with
\(\xi\) and \(\xi\Gamma\). Both have Swan conductor
\(h>t_0-\tfrac12\), with ordinary coefficients \(D,D+H\):
the norm is trace to first order on \(U_L^b\), since \(2b>h\).
For \(h=2i\) the two middle sums agree term by term, since
\(i\ge b_m\) gives
\(\Gamma(1+T^iu)=\psi_L(HT^iu)\) for every \(u\in\OO_L\).
At odd \(h\) there is no middle sum. In the squared Tate factors
the additive constants square to one and the evaluations at
\(D\) and \(D+H\) cancel the respective square denominators in
the norm terms of that lemma. Thus for
\(V=\rec_{2,F}(\tau)|_{W_L}\) the quotient is
\[
 \frac{\eps_L(s,V\otimes\Gamma,\psi_L)}
      {\eps_L(s,V,\psi_L)}
 =\Gamma(N(C+H))^{-1}
  \lambda_{0,L}(1+H/C)^{-1}\xi(N(1+H/C))^{-1}.
\]
The last two factors combine by norm transitivity to give
\(\lambda_c(N_{EL/E}(1+H/C))^{-1}\), since \(1+H/C\) is
principal. Also \(v_L(N(C+H))=-2h\), so the unramified
sign in \(\Xi_\pi\) is invisible. The squared induction
constant is one, and the four unramified twists in the
denominator contribute sign \((-1)^{2h}=1\), since the
quadratic parameter has Swan conductor \(2h\).
This gives \eqref{rev-unr-dominant-ratio} over \(F\).
The comparison for the reduced pair therefore proves equality
for the original tensor product by transfer of the scalar twists.
\end{proof}

\subsection{Stability for sufficiently deep tests}

\begin{proposition}\label{rev-unr-deep}
Let \(\pi\) be a fixed irreducible generic representation of
\(\GL_4(F)\) with central character \(\omega\). For every
quadratic supercuspidal \(\tau\) of sufficiently large break, the
Euler factors of the pair and its dual are one, and
\begin{equation}\label{rev-unr-deep-product}
 \eps_F(s,\pi\times\tau,\psi_F)=
 \eps_F(s,\tau\otimes(\omega\circ\det),\psi_F)
                  \eps_F(s,\tau,\psi_F)^3 .
\end{equation}
The bound depends only on the congruence levels of two fixed
Whittaker seeds, for the source and the reference with central
character \(\omega\), and the breaks of the rank-two
supercuspidals in the cuspidal support of \(\pi\).
\end{proposition}

\begin{proof}
Choose three unramified unitary characters \(\alpha_2,\alpha_3,\alpha_4\)
with product one such that none of \(\omega,\alpha_2,\alpha_3,\alpha_4\)
differ by \(|\cdot|^{\pm1}\). Only finitely many equalities have to be
avoided. Their normalized principal series is irreducible with central
character \(\omega\). Its quadratic local factor is the displayed
product, since the three unramified twisting multipliers at \(\tau\)
multiply to one. In the segment formula for \(L(s,\pi\times\tau)\),
a nonconstant factor requires that \(\tau\) be an unramified twist
of the dual of a rank-two supercuspidal in the fixed cuspidal
support of \(\pi\) \cite[Proposition~8.1 and Theorems~8.2, 9.5]{JPSS}.
Unramified twists and duals preserve the break. Above all those
breaks both Euler factors are one, and the same holds for the
principal-series reference. Thus the JPSS functional equation
computes the epsilon factor by the quotient of its two integrals.

Genericity supplies a Whittaker function nonzero at the identity:
translate any nonzero Whittaker function to such a value. Normalize
a seed for each representation to value one and choose \(N\) so both
are fixed on the right by \(\mathsf K_N^{(4)}\). For a minimal ramified test use
\(r_\tau=2a-1,\ \ell=\lceil a/2\rceil\), with \(\ell-3\ge N\).
In the polynomial lemma take the nilpotent operator \(J_4\) and
use its monomial basis. Put
\(D=\diag(1,T^a,T^{2a},T^{3a})\) and let \(P'\)
be the upper unitriangular change of basis with columns
\(1,Z,g_X(Z),Zg_X(Z)\). First replace each seed \(v(g)\) by
\(v(DP'g(P')^{-1}D^{-1})\), and then project it on the right
ordinary and upper characters. Value one is preserved: on
\(\mathsf K_b^{(4)}\) factor \({P'} {\varkappa} {P'}^{-1}=u l\) with both factors at
depth \(b\). The weighted lower part lies in \(\mathsf K_N^{(4)}\), and
the three adjacent upper entries agree with the ordinary trace modulo
\(T^{2b}\). The upper projector preserves the value by left
Whittaker equivariance at the identity.

For the original integral,
the upper-right unipotents impose \(r g\equiv r\pmod{T^b}\);
Lemma~\ref{rev-unr-determinant} and the quadratic middle-digit
commutator in the proof of \eqref{rev-unr-original} cut the support
to \(N_2\mathsf K_b^{(2)}\). The upper-left block of the polynomial
operator is \(G\), so on this support the two ordinary characters
cancel. Both normalized seeds therefore give precisely the quotient
volume in \eqref{rev-unr-original}. This support argument uses only
the projected right characters and the quadratic test vector.

By Lemma~\ref{rev-unr-column} at the dual support we have
\(g^{-1}e_1\equiv M_B e_1\bmod T^{\ell-2}\), \(B=X^4/T^2\).
The quadratic type vector is supported on
\(N_2E^\times \mathsf K_\ell^{(2)}\). To see this, start with the inducing line on \(E^\times(1+\frP^a)\). For even \(a\),
\(\frP^a\) is contained in \(T^\ell M_2(\OO_F)\).
For odd \(a=2j+1\) the only additional entry beyond
\(T^{j+1}M_2(\OO_F)\) is the lower digit, supplied by
multiplication by \(1+T^jzX\). Both subsequent projectors are
supported in \(\mathsf K_\ell^{(2)}\). Thus after choosing a representative
\(g=M_e {\varkappa}\), \({\varkappa}\in \mathsf K_\ell^{(2)}\), multiplication of the
column congruence by \({\varkappa}\) gives
\(e^{-1}\equiv B\bmod T^{\ell-2}\OO_E\).
Here \((1,X)\) is an integral basis. Hence \(e\) is a unit and
\(gM_B\in \mathsf K_{\ell-2}^{(2)}\).

We use \eqref{rev-unr-polynomial} with
\(S=\diag(I_2,TI_2)\):
set \(B'=P'S^{-1}\),
\(R'={B'}^{-1}(g_X(J_4)/T)B'\), \(U=P(M_B^{-1})R'\).
All of \(U,R'\) and their inverses are integral, and
\(P(g)=U u' {R'}^{-1}\) with
\(u'=U^{-1}\diag(I_2,gM_B)U\in \mathsf K_{\ell-2}^{(4)}\).
For a projector term \(t\), \(StS^{-1}\in \mathsf K_{\ell-1}^{(4)}\).
Thus \(u' {R'}^{-1}StS^{-1}R'\in \mathsf K_{\ell-2}^{(4)}\),
which is carried by \(B'\) into \(\mathsf K_{\ell-3}^{(4)}\). Factor the
result as upper unipotent times lower triangular. After the
diagonal weighting the lower-triangular factor fixes both seeds. The upper-unipotent factor
contributes the same generic value. Finally
\[
   DB'R'{B'}^{-1}D^{-1}
     =(n_X/T)I+p_XT^{a-1}J_4+T^{2a-1}J_4^2 .
\]
This is the same central scalar times a \(\mathsf K_N^{(4)}\)-element in
both representations. The original and dual integrals therefore
agree with those for the reference, with every factor in
\eqref{rev-unr-integral-transport} unchanged.

For an integral break \(h>0\) take
\(\ell=\lceil h/2\rceil\ge N\ge1\), \(b=h+1-\ell\).
Write the test as a determinant twist of a minimal type, with
\(h_0\) its minimal exponent (zero at tame level, and
\(2h_0-1\) the Swan conductor for a ramified minimal type).
In the notation of Lemma~\ref{lem:quadratic-companion-projector} put
\[
 Z=T^hC_\chi+T^{h-h_0}Z_0,\qquad G=M_Z,\qquad C=G^4 .
\]
At tame level take \(Z_0\) of primitive reduction.
Here \(Z\) is a unit. Indeed, at equal unramified depth the
non-ground residue survives scalar translation. In every other
case the scalar supplies the leading unit, since in the ramified
case \(Z_0\) is a uniformizer. Thus \(G,C\in\GL_2(\OO_F)\)
in the basis \((1,Z)\), even if \(\OO_F[Z]\) is a proper order.
Apply that lemma in this basis, including its upper projection
after the change of basis. The resulting test vector has value
one and both right laws at \(b,\ell\), independently of
\(h-h_0\).

Use \(a=h,\ \delta=1,\ S=I_4\) and the polynomial
\(g_Z(Y)=Y^2+p_ZY+n_Z\) of \(Z\) in the nilpotent construction.
In the original integral the last-row condition and
Lemma~\ref{rev-unr-determinant} give a representative in
\(\mathsf K_\ell^{(2)}\). When \(h=2\ell\) its digit \(Y\) has
\(rY=0\) and \(y_{11}+y_{22}+\bar p_Zy_{21}=0\) by the upper
commutator as in \eqref{rev-unr-original}. Thus even for unit
\(p_Z\) only the removable upper entry remains. The ordinary
laws again give the same nonzero quotient volume.

In the dual chart take a lower left block \(D_0\in T^bM_2(\OO_F)\)
with \(rD_0=0\). Its ordinary trace is zero since the upper right
block of multiplication by \(J_4\) in the grouped basis is
\(Ce_1r\). Its left generic phase is \(\psi_h((D_0c)_1)\), forcing
\(c\in T^\ell\OO_F^2\). Remove the column by its trivial upper
character. Now all \(D_0\) are available, giving
\(g^{-1}e_1\equiv Ce_1\bmod T^\ell\) by comparing
\(rD_0g^{-1}e_1\) with \(rD_0Ce_1\).
Lemma~\ref{rev-unr-determinant} allows \(gC\in\mathsf K_\ell^{(2)}\)
after changing the quotient representative.

In \eqref{rev-unr-polynomial} the matrices \(P',R',U\) and their
inverses are integral since \(n_Z\) is a unit. For every projector
term both \(u'\) and \({R'}^{-1}tR'\) now belong to
\(\mathsf K_\ell^{(4)}\), as does their product conjugated by \(P'\).
Its weighted lower triangular factor fixes both seeds since
\(\ell\ge N\). This compares the entire upper phase term by term,
including the middle digit. The final matrix
\(n_ZI+p_ZT^hJ_4+T^{2h}J_4^2\) acts by the same central value.
Changing back from the scaled additive character has the same
multiplier for the two sources by equality of central characters.
This proves the comparison with the reference in both cases.
\end{proof}

\begin{corollary}[Deep quadratic tests in ranks two and three]
\label{cor:lower-rank-deep-quadratic}
Fix a supercuspidal \(\pi\) of rank \(r=2\) or \(3\) and put
\(\sigma=\rec_{r,F}(\pi)\). For every quadratic
supercuspidal \(\tau\) of sufficiently large break, the Rankin--Selberg factors of \(\pi\times\tau\) agree with the
Weil factors of \(\sigma\otimes\rec_{2,F}(\tau)\),
including the dual identities.
\end{corollary}
\begin{proof}
Write \(\omega=\omega_\pi\). Induce \(\pi\) and \(4-r\) trivial
characters by normalized parabolic induction to \(\GL_4(F)\).
These length-one segments are pairwise unlinked, so the induction
is irreducible and generic \cite{Zelevinsky}. Its central character
is \(\omega\). Above the bound of Proposition~\ref{rev-unr-deep},
JPSS multiplicativity cancels the \(4-r\) extra standard factors,
giving
\[
 \eps(s,\pi\times\tau,\psi_F)
 =\eps(s,\tau\otimes(\omega\circ\det),\psi_F)
       \eps(s,\tau,\psi_F)^{r-1}.
\]
Here the pair Euler factors are one for sufficiently large breaks by
\cite[Proposition~8.1]{JPSS}.

On the Weil side put \(V=\rec_{2,F}(\tau)\) and
\(W=\sigma-\det\sigma-(r-1)\mathbf1\) in the representation ring.
The standard conductor comparison in rank two gives \(V\) the
single break of \(\tau\). Increase the bound until this break is
positive and exceeds twice every break of \(\sigma\) and
\(\det\sigma\). Then \(W\) has dimension zero and trivial
determinant, and \cite[Theorem~4.6]{DeligneHenniart} gives
\(\eps(W\otimes V,\psi_F)=1\). The same theorem applies to
each unramified twist of \(V\), giving the identity for all \(s\).
An upper ramification group at a parameter strictly between the source breaks
and the break of \(V\) acts trivially on the source and has no
invariants on \(V\). Thus all the Weil Euler factors, including
the dual ones, are one. Now \(\det\sigma=\omega\) by the
lower-rank determinant theorem, and the rank-two standard
character-twist comparison identifies the factors for \(V\) and
\(V\otimes\omega\) with those in the display. Applying \cite[Theorem~4.6]{DeligneHenniart} to the dual virtual source and $V^\vee$ gives the contragredient identities; determinant covariance then gives every nontrivial additive character.
\end{proof}

For each fixed source in Corollary~\ref{cor:lower-rank-deep-quadratic},
the quadratic tests below the stability bound lie in finitely many inertial classes.
Indeed the bounded break bounds the conductor. Casselman's newvector
theorem \cite{Casselman73} then gives vectors fixed by a single
principal congruence subgroup, and Bernstein's finiteness theorem
\cite{Bernstein84} gives finitely many supercuspidal inertial classes
with such vectors. The bound here depends on the source.

One can also deduce this finiteness directly from the known
quadratic correspondence and its compatibility with unramified
twists. Let \(b\ge0\) bound the upper breaks of the irreducible
two-dimensional parameters. After an unramified twist the image
is finite, since some power of Frobenius centralizes inertia
and acts by a scalar. In the imprimitive case the two lines
give a quadratic inducing field whose permutation action has
break at most \(b\). The inducing character has break at most
\(2b\) by the quadratic Herbrand function. For each such field
there are finitely many possible unit restrictions, and
unramified characters of the field extend from the ground Weil
group by taking a root of the Frobenius value.

In the primitive case the projective wild image is nontrivial,
since otherwise tame inertia gives a cyclic projective inertia
group whose eigenspaces are permuted, forcing scalar inertia
and then reducibility. The centre of the projective wild
image cannot be cyclic, since its inverse image would be
abelian normal and hence scalar by the same eigenspace
argument. Its subgroup killed by the residue characteristic
is thus noncyclic. A noncyclic elementary abelian subgroup
of \(\mathrm{PGL}_2(\C)\) is a four-group and is its own
centralizer. Indeed, diagonalize a nonidentity element.
A commuting projective transformation preserves its fixed
pair, and can exchange the points only for an involution.
In coordinates with one involution \(z\mapsto-z\) and another
\(z\mapsto1/z\), only the four transformations
\(z\mapsto\pm z,\pm1/z\) centralize both.
Conjugation on this normal four-group bounds the projective
image order by \(4\cdot6\).

In both arguments there are only finitely many kernel fields
of the indicated permutation or projective actions. Their
degrees are bounded and the discriminant exponents are bounded
by the degree times \(1+b\), by the conductor of the regular
representation. Over the maximal unramified subfield, the
Eisenstein polynomials of each such degree and bounded
discriminant exponent form a compact set, and the extension
is locally constant there by Krasner's lemma. For a fixed
finite quotient there are only finitely many projective actions
up to conjugacy in the primitive case, by the displayed
four-group and its finite normalizer. Two lifts of the same
action differ by a character trivial above \(b\), again
leaving only finitely many unit restrictions.

\subsection{Completion of the unramified quartic stratum}

\begin{theorem}[Comparison for an unramified quartic inducing field]\label{rev-unr-exhaustion}
Let $L/F$ be unramified quartic, $\Gamma$ a regular quasi-character of
$L^\times$, $\Sigma_\Gamma=\Ind_{W_L}^{W_F}\Gamma$, and $\pi_\Gamma$
its maximal-order type as in Proposition~\ref{prop:unramified-quartic-character-comparison}.
Then $(\pi_\Gamma,\Sigma_\Gamma)$ satisfies \eqref{eq:matching-relation}
for every character and every generic quadratic test, including the
dual identities.
\end{theorem}
\begin{proof}
Proposition~\ref{prop:unramified-quartic-character-comparison} gives
the character tests.

\emph{Scalar reduction.}
We reduce the source once for all quadratic tests. At a positive
depth \(i\) the norm from \(L\) to \(F\) on the last unit quotient is
given by
\[
 N_{L/F}(1+T^i x)\equiv
 1+T^i\Tr_{L/F}(x)\pmod {T^{i+1}}.
\]
Thus a leading residue in \(k\) can be cancelled by a character
of \(U_F^i/U_F^{i+1}\) extended to \(F^\times\). Each step lowers
the depth and preserves the Frobenius orbit. Write the resulting
factorization as \(\Gamma=\Gamma_0(\chi\circ N_{L/F})\).
The twist identities transfer \(\chi\) to the test on both sides.
In particular an unramified quadratic label becomes
\(\eta(\chi\circ N_{K/F})\), still regular.
We may now write \(\Gamma\) for \(\Gamma_0\), of depth \(m\), and
work in Definition~\ref{def:integral-quartic-pairs}(1).

\emph{Unramified quadratic tests.}
For the quartic-field family, the matching comparisons in
Remark~\ref{tab:matched-unramified-tests} are given by Theorems~\ref{thm:quartic-smaller-residual},
\ref{thm:odd-half-break-comparison},
\ref{thm:even-strict-half-break-comparison},
\ref{thm:quartic-crossing-comparison},
Corollaries~\ref{cor:tame-strict-half-break-comparison}
and~\ref{cor:midpoint-local-comparison}, and
Theorem~\ref{thm:strict-short-comparison}.
These rows exhaust \(0\le h,h_0<m\). In the midpoint range
\(h_0>m/2\), write \(m=2\ell-1+\kappa\), \(\kappa\in\{0,1\}\).
Then \(m-h_0\le\ell-1\), as those calculations require.
Every comparison retains the complete quasi-characters and all
spectral and additive normalizations.
Theorem~\ref{thm:depth-zero-quartic-quadratic} supplies the depth-zero
case. Lemma~\ref{lem:unramified-quadratic-test-reduction} now gives
every regular unramified quadratic test.

\emph{Ramified quadratic tests.}
Write \(\tau=\tau_0\otimes(\nu\circ\det)\) with \(\tau_0\)
scalar-minimal of odd Swan conductor. Put
\(b=\Sw(\tau_0)/2\) and \(j=\Sw(\nu)\).
If \(j<b\), the test itself is scalar-minimal. If \(b<j\le m\),
transfer \(\nu\) to the source. This preserves its depth and
leading degree, since the leading residue changes at most by
an element of \(k\). If \(j>\max\{b,m\}\), apply
Proposition~\ref{rev-unr-scalar-dominant}, including when \(m=0\).
These alternatives exhaust the twists since \(b\) is half-integral.

It remains to compare a scalar-minimal test of break \(b\) with
the resulting source. For \(b<m\) use
Theorem~\ref{thm:quartic-lower-ramified-quadratic}.
For \(b>m\) and quadratic leading residue, use the factorization
\(\Gamma=\lambda(\xi\circ N_{L/K})\) constructed in the proof of
Lemma~\ref{lem:unramified-quadratic-test-reduction}. If
\(h_0=\Sw(\lambda)>0\), apply Theorem~\ref{rev-mix-theorem}.
Proposition~\ref{rev-unr-remaining-minimal} treats \(h_0=0\),
primitive leading residue and depth zero. Its adjacent primitive
case at even \(m>0\), including the scalar translates of depth
at most \(m\), is Corollary~\ref{cor:adjacent-ramified-scalar-twists}.

Undoing the initial transfer gives the comparison for the original pair.
Proposition~\ref{prop:unramified-candidate-bijection} identifies the
determinant. Lemma~\ref{rev-all-normalizations} gives the dual
identities and the non-supercuspidal tests.
\end{proof}

\chapter{The unramified quadratic stratum}\label{part:unramified-quadratic}

For unramified inducing degree two the inducing datum is itself
two-dimensional. We first extract its extended type from the quartic
type. The inducing representation and the quadratic test are defined
over different fields, so we compare them after passing to the
unramified quadratic extension. Theorem~\ref{rev-period-complete}
gives the resulting comparison for period-two types.

\section{Inducing characters for period-two types}\runningguide{Part \thepart\quad\S\thesection\qquad Inducing characters for period-two types}
\label{rev-period-section}

Let \(K/F\) be the unramified quadratic extension, let \(\sigma\) denote its
nontrivial automorphism, and put \(\psi_K=\psi_F\circ\Tr_{K/F}\).
A regular supercuspidal
representation \(\Pi\) of \(\GL_2(K)\) with trivial unramified
self-twist group gives the pair
\[
  \pi=\operatorname{ind}^{\mathrm{alg}}_{K/F}\Pi,\qquad
  \Sigma=\Ind_{W_K}^{W_F}\rec_{2,K}(\Pi).
\]
The first induction is that of extended simple types; use
\(T\) for the uniformizer of \(F\), \(q\) for its residue cardinality
and \(k_2\) for the residue field of \(K\). All relative norms of type
fields below are determinants of multiplication. This convention applies
also to inseparable quadratic type fields.

At the minimum break under scalar twists from \(F\), the quadratic tests
of \(\pi\) divide as in Remark~\ref{tab:period-two-comparison}.
At a half-integral minimum the leading residue is
\(\overline{X^2/T}\in k_2\), where \(X\) is the ramified uniformizer
of Proposition~\ref{rev-period-normalizer}.
Proposition~\ref{rev-period-scalar} gives the scalar factors at this
minimum. Proposition~\ref{rev-period-shift} restores the scalar twists.

\begin{remark}[Quadratic tests for period-two types]
\label{tab:period-two-comparison}
At integral minimum break,
Corollary~\ref{cor:unramified-quadratic-exhaustion} gives the
unramified quadratic tests, and
Propositions~\ref{rev-period-prop-9} and~\ref{rev-period-prop-10}
give the minimal ramified tests below and above the source break.

At half-integral minimum with leading residue outside \(k\), the
quartic coefficient is primitive. Propositions~\ref{rev-period-prop-4}--\ref{rev-period-prop-8}
compare the source and test breaks for each test field.
When the leading residue lies in \(k\) and the coefficient is repeated
with cuspidal residue type, Propositions~\ref{rev-period-prop-11},
\ref{rev-period-prop-14} and~\ref{rev-period-prop-15} treat tests
with the same or a different ordinary coefficient.

For positive derived Swan conductor and rational leading residue,
Proposition~\ref{rev-period-prop-13} treats unequal breaks or
distinct leading residues. At matching leading data, compare the
test polynomial with the rational approximation through the ordinary
cutoff and apply Propositions~\ref{rev-period-prop-16},
\ref{rev-period-prop-18}, \ref{rev-period-prop-21}
and~\ref{rev-period-prop-22}.
\end{remark}

\subsection{The inducing character and its scalar factors}

\subsubsection{Restriction to the unramified field and the residue character}

\begin{lemma}\label{rev-period-arithmetic}
With logarithmic additive character, the arithmetic factor for a
quadratic supercuspidal test \(\tau\) is
\[
 \begin{cases}
 \eps_K(s,\Pi\otimes\eta,\psi_K)
 \eps_K(s,\Pi\otimes\eta^\sigma,\psi_K),
       &\rec_{2,F}(\tau)=\Ind_{W_K}^{W_F}\eta,\\
 \eps_K(s,\Pi\times\tau_K,\psi_K),
       &\rec_{2,F}(\tau)|_{I_F}\text{ is irreducible}.
 \end{cases}
\]
Here \(\tau_K=\rec_{2,K}^{-1}(\rec_{2,F}(\tau)|_{W_K})\),
with the full label of Proposition~\ref{prop:tamelabel} in the
odd-Swan case.
The Euler factors on the Weil side and their duals are one.
\end{lemma}
\begin{proof}
Write \(\rho=\rec_{2,K}(\Pi)\).
The tensor identity for induction gives
\(\Sigma\otimes R=\Ind_{W_K}^{W_F}
  (\rho\otimes R|_{W_K})\) for \(R=\rec_{2,F}(\tau)\).
The induction constant occurs to exponent four, so is one for a
quadratic unramified extension. In the first case
\(R|_{W_K}=\eta\oplus\eta^\sigma\). In the second case both \(\rho\) and \(R|_{W_K}\) are irreducible
on inertia. We apply Theorem~\ref{thm:local-ramified-quadratic-pairs}
over \(K\). The absence of an unramified self-twist makes \(\rho|_{I_F}\) irreducible by Clifford theory. If its isomorphism class were fixed by Frobenius, a Frobenius intertwiner would extend it to \(W_F\). The restriction of that extension to \(W_K\) differs from \(\rho\) by an unramified character of \(W_K\), which also extends to \(W_F\). This would give \(\rho^\sigma\simeq\rho\), contrary to regularity. Thus \(\Sigma|_{I_F}\) has two distinct two-dimensional constituents interchanged by Frobenius. Neither can equal a one-dimensional inertia constituent
or an irreducible two-dimensional constituent fixed by Frobenius.
Dualizing the Clifford-theory decomposition gives the corresponding assertion for the duals.
\end{proof}

Write \(\frP\) for the radical of a period-two hereditary order,
\(H^1\subseteq J^1\) for its simple-character and Heisenberg subgroups,
and \(J\) for the extended type group. Write \(\Lambda\) for the type on
\(J\). The two Heisenberg quotients needed below have dimensions \(q\) and
\(q^2\); the next lemma computes their torus multiplicities.

\begin{lemma}\label{rev-period-torus}
Let a cyclic group \(S\) of order \(q+1\) act on a finite Heisenberg
representation \(V\). Suppose every \(t\ne1\) fixes only zero on its
symplectic quotient. For \(\dim V=q\) exactly one character of \(S\) is
absent and every other character occurs once. For \(\dim V=q^2\) exactly
one character has multiplicity \(q\), and every other character has
multiplicity \(q-1\).
\end{lemma}
\begin{proof}
A lift of a point of the symplectic quotient spans a line of
\(\End(V)\). The perfect commutator pairing gives these
lines distinct conjugation characters, so they form a basis of
\(\End(V)\). At \(t\ne1\) only the scalar line contributes
to the trace on this space. Thus \(\lvert\tr_V(t)\rvert^2=1\).
If \(m_\alpha\) are the character multiplicities and \(d=\dim V\),
orthogonality gives
\[
 \sum_\alpha m_\alpha=d,\qquad
 \sum_\alpha m_\alpha^2=(d^2+q)/(q+1).
\]
The case \(d=q\) is the omitted-weight computation of Lemma~\ref{rev-omitted-weight}. For \(d=q^2\)
the sum of \((m_\alpha-q+1)^2\) and the sum of \(m_\alpha-q+1\)
both equal one. These identities give the assertions.
\end{proof}

\begin{lemma}\label{rev-period-green}
Let \(\vartheta\) be the regular \(k_2^\times\)-character of a finite
cuspidal representation of \(\GL_2(k)\). On the nonsplit torus
its restriction contains each extension of \(\vartheta|_{k^\times}\)
once, except \(\vartheta\) and \(\vartheta^\sigma\).
\end{lemma}
\begin{proof}
The sum of all the extensions vanishes off \(k^\times\) and has value
\((q+1)\vartheta(t)\) at \(t\in k^\times\). Subtract the two conjugate
characters. The result at a rational scalar is
\((q-1)\vartheta(t)\), and at any other torus element it is
\(-\vartheta(t)-\vartheta(t^\sigma)\). These are the character values
of the finite cuspidal representation.
\end{proof}

\subsubsection{The uniformizer and scalar action at half-integral minimum}

\begin{proposition}[The ramified uniformizer on the period-two type]\label{rev-period-normalizer}
Suppose the minimal Swan of \(\Pi\) is \(2a-1\) with \(a\ge1\). Choose
the odd-level coefficient \(\beta\) with uniformizer \(X=T^a\beta\).
Put \(P_0=F[\beta]\) and \(P=P_0K\), as embedded in endomorphisms
of the underlying four-dimensional \(F\)-space. The two possibilities
are \([P_0:F]=4,\ P=P_0\), and \([P_0:F]=2,\ P/P_0\) unramified
quadratic. In both cases \(P/K\) is ramified quadratic. Write \(J\)
for the extended quartic type group, \(H^1\) for its simple-character
subgroup and \(\frP\) for the radical of the lattice-chain order.
Write \(H_K^1\subset J_K^1\) for the simple-character and Heisenberg
subgroups of the interior type. Set
\[
 C=J\cap\GL_2(K),\qquad
 \frP_K^a=\frP^a\cap\End_K(P).
\]
Assume \(C=P^\times(1+\frP_K^a)\),
\(J_K^1=H_K^1\subset H^1\), and \(X\) acts by a scalar on the
upper Heisenberg representation extended to \(J\). Then the interior type prescribed by algebraic induction has the same value
at \(X\) as the upper scalar, with the upper finite cuspidal factor
included. This includes both possible residue classes of
\(\overline{X^2/T}\), rational and nonrational.
The distinguished character is read on the entire group \(C\),
including its principal field units.
\end{proposition}
\begin{proof}
Use the paired reference extensions \(\kappa^0,\kappa_K^0\)
normalized at \(T\) in \cite[\S\S5.4--5.7]{BH14}. Denote the
fields of that presentation by \(D_0,D=D_0K\), allowing for a
different choice of the odd coefficient field \(P\). Here
\(D/K\) is ramified quadratic and \(D/D_0\) is unramified
of degree one or two. By \cite[(2.3.1)]{BH14},
\(C=J_K\) and \(C\cap J^1=J_K^1\). The unique maximal normal
pro-\(2\) subgroup of \(C\) is
\(U_P^1(1+\frP_K^a)=J_K^1\), since the quotient is the
product of an infinite cyclic group and \(k_2^\times\).

Put \(y=\overline{X^2/T}\), \(z=y^{-1/2}X\), using the
constant lift. Since \(z^2/T\in U_P^1\), the image of \(z\)
in \(C/(T^{\mathbf Z}J_K^1)\) has order dividing two. Thus
\(z\in{}_pJ_K(T)\). By \cite[\S5.5]{BH14} this subgroup
lies in \({}_pJ(T)\), so \(z\in D_0^\times J^1\). This
argument uses only the interior class of \(z\).

Lemma~\ref{lem:rev-found-trace-quotient} for any
\(\zeta\in k_2^\times\setminus k^\times\) gives
\begin{equation}\label{rev-period-trace-ratio}
 \kappa_K^0(z)=\tr\kappa^0(\zeta z)/
                \tr\kappa^0(\zeta).
\end{equation}
For rational \(y\) both reference extensions kill \(y^{1/2}\),
so the ratio gives the upper scalar at \(X\).
Otherwise take \(\zeta=y^{1/2}\). The numerator is the trace
of the scalar \(\kappa^0(X)\). The reference extensions are
unitary since \(T\) acts trivially and the groups are compact
modulo \(T^{\mathbf Z}\). Thus
\(\lvert\tr\kappa^0(\zeta)\rvert=\dim\kappa^0\), forcing
\(\kappa^0(\zeta)\) to be scalar. Its determinant is one by
\cite[\S5.6, Lemma~2]{BH14}. Its order is odd and the dimension
a power of two, so it is the identity. The interior reference
character kills \(\zeta\) as well, proving the same equality at \(X\).

In multiplicity two, \(y\) must be rational. Indeed the interior
reference extension is Galois invariant up to conjugacy by
\cite[\S5.6, (5.7.1)]{BH14}. Thus \(\Pi^\sigma\) differs
from \(\Pi\) by a tame determinant twist, the quotient of the
conjugate tame label and the original one. For the minimal
representative \(\Pi_0\) this gives
\(\Pi_0^\sigma\simeq\Pi_0\otimes(\omega\circ\det_K)\)
for a scalar \(\omega\). Its Swan is \(<a\), since otherwise
Lemma~\ref{lem:quadratic-high-scalar-gj} gives even Swan.
For any tame \(\tau\), the quotient under further twisting
by \(\tau\) is \(\tau(N_{P/K}\beta)^{-1}\) by
Lemma~\ref{lem:quadratic-low-scalar-gj}, since adding the
coefficient of \(\omega\) changes the norm only by a principal
unit. On the conjugate it is \(\tau((N_{P/K}\beta)^\sigma)^{-1}\).
The residue of \(T^{2a-1}N_{P/K}\beta\) is \(y\) by the
Eisenstein equation for \(X\). Tame characters separate the
residues, giving \(y=y^\sigma\).

Consequently \(X\in D_0^\times J^1\) in both cases, since
\(K\subset D_0\) in multiplicity one. Write \(X=xj\) with
\(x\in D_0^\times\) and \(j\in J_K^1\), using the intersection
above. For the tame label \(\xi\) on \(K^\times\) the interior
value at \(x\) is \(\xi(N_{D/K}x)\) by \cite[(3.1.1)]{BH14}.
The upper finite factor has this same value in multiplicity one,
and in multiplicity two this is its central character on
\(D_0^\times\) by \cite[(3.5.1)]{BH14}. Both finite factors
kill \(j\). The common value is also \(\xi(N_{P/K}X)\), by
taking the \(K\)-determinant. This proves the assertion.
\end{proof}

\begin{proposition}\label{rev-period-shift}
The identification of the two extended types is preserved under an
\(F^\times\)-character twist \(\chi\), with interior twist
\(\chi_K=\chi\circ N_{K/F}\).
\end{proposition}
\begin{proof}
Here \(K/F\) is the unramified interior extension and the same
ground uniformizer \(T=\varpi_F\) is used on both sides.
First write \(\chi=\chi_{\mathrm t}\chi_{\mathrm w}\), where \(\chi_{\mathrm t}\) agrees with \(\chi\) on \(\mu_F\) and \(\varpi_F\) and is trivial on \(U_F^1\). The character \(\chi_{\mathrm w}\) is trivial on those chosen representatives and has finite \(p\)-power image. The tame/unramified part acts on the finite residue label by its norm pullback, exactly as in the local algebraic identity \cite{BH14} (5.8.3).

For \(\chi_{\mathrm w}\), Lemma~\ref{lem:actual-shift} gives the paired simple characters on the same upper and interior groups. Twisting the upper Heisenberg representation \(\eta\) by \(\chi_{\mathrm w}\circ\det_F\) gives the irreducible representation containing the new simple character. Its dimension is unchanged. The alternating pairing on \(J^1/H^1\) is unchanged because determinants of commutators are one. Moreover every intertwiner of a beta-extension remains an intertwiner after ambient twisting: the determinant character is invariant under conjugation. Thus the twisted extension has the same extension and intertwining properties.

For the normalized extensions in \cite[\S5.6, Lemmas~2--3]{BH14}, the uniformizer remains in the kernel. The determinant normalization on the tame complementary subgroup also remains valid. Indeed the quotient of a tame complementary subgroup \(C_T(\varpi_F)\) by \(C_F(\varpi_F)\) is finite of order prime to \(p\); a character of \(p\)-power order trivial on the latter is trivial on the former. Applied to \(\chi_{\mathrm w}\circ\det_F\), this gives the required normalization. The corresponding interior determinant character is the same restriction by the norm identity.

The sign and character in \cite{BH14} (5.6.1) depend on the same finite symplectic module, so they are unchanged. At its residue-torus element \(\zeta\), the twisting factor is one, since \(\det_F\zeta\) has order prime to \(p\). At every permitted interior element \(h\), the two sides of that trace identity acquire the identical factor
\[
 \chi_{\mathrm w}(\det_F h)
   =\chi_{\mathrm w}\bigl(N_{K/F}\det_Kh\bigr).
\]
The uniqueness in \cite[\S5.6, Lemma~3]{BH14} therefore identifies the twisted upper and interior extensions as the paired normalized extensions. The finite residue representations are then attached by the same local rule, and their actual extended types satisfy
\[
 \lambda'=\lambda\otimes(\chi\circ\det_F),\qquad
 \lambda'_K=\lambda_K\otimes(\chi_K\circ\det_K).
\]
Finally compact induction commutes with an ambient character twist.
\end{proof}

Choose the \(K\)-basis \(1,X\) of \(P\). In characteristic two the
polynomial of \(X\) is \(W^2+p_XW+n_X\).
Here \(v_K(n_X)=1\) and \(p_X\in T\OO_K\).
When the leading residue is rational, approximate these coefficients
by \(p_*,n_*\in F\), matching each initial constant-field coefficient
for as long as possible. The polynomial \(W^2+p_*W+n_*\) is Eisenstein.
Its multiplication companion is denoted by \(x\) in the same basis.
Let \(E=F[x]\) and \(B=\End_E(P)\). A degree in this
subsection is a degree in the period-two lattice chain. In particular
\(T\) has degree two.

\begin{lemma}\label{rev-period-approx}
Suppose at least one coefficient of \(X\) is nonrational. Let \(d\)
be the smaller of \(2v_K(n_X-n_*)\) and \(2v_K(p_X-p_*)+1\).
Assume \(d\ge3\). The commutator critical exponent of the simple
stratum with coefficient \(T^{-a}X\) is \(d-2a-1\).
In particular \(d\le 2a\) for a simple stratum at level zero.
\end{lemma}
\begin{proof}
The matrix \(X-x\) has only a last column and has degree \(d-1\).
On each \(F\)-linear block of size two define
\[
 s_E(M)=\tr(M)+
      \bigl(\tr(Mx)+p_*\tr(M)\bigr)/x .
\]
Write \(\partial_x\) for coefficient of \(x\) in \(E=F+Fx\). Pairing
with \(1,x\) verifies
\(\partial_x(x\,s_E(M)v)=\tr(M M_v)\) for \(v\in E\),
where \(M_v\) is multiplication by \(v\).
The pairing is perfect even for an inseparable polynomial. Applied
blockwise, it defines a \(B\)-bimodule corestriction taking
\(\frP^i\) into \(\frP^i\cap B\). Here the matrix unit
\(E_{11}\) has unit image, giving surjectivity on every ideal by
bimodule linearity. In particular it annihilates commutators with \(x\).
One has
\[
 s_E(X-x)=(p_X-p_*)+(n_X-n_*)/x .
\]
Its coefficient at degree \(d-1\) is nonrational. Indeed the two
candidate degrees have opposite parity, and after a power of \(x\)
is removed the normalized rational leading unit is nonzero.
The first nonrational digit of the chosen coefficient therefore survives.

If \([X,A]\in\frP^d\) with \(A\) integral,
then \([x,A]\in\frP^{d-1}\). Match \(A\) by an
\(E\)-linear map \(A_B\) on two \(E\)-basis vectors adapted to the
chain. On their products by \(x\) the error has degree at least
\(d-1\), hence \(A-A_B\in\frP^{d-2}\).
Applying \(s_E\) to \([X,A]\) discards the commutator with \(x\).
The error from replacing \(A\) by \(A_B\) in the remaining term
has degree at least \(2d-3\ge d\). Thus the reduction of \(A_B\)
commutes with the nonrational coefficient just computed. In
\(\End_k(k_2)\) its centralizer consists of the
multiplications by \(k_2\). These are exactly the degree-zero residues
of \(\OO_P\) on the two successive grades. At degree \(d-1\)
every integral \(A_B\) is admitted, including maps outside this
centralizer. Passing from \(X\) to \(T^{-a}X\) subtracts \(2a\)
from the critical exponent. Simplicity at level zero makes it negative.
\end{proof}

\begin{lemma}\label{rev-period-scalar-x}
Let the top stratum be as in Lemma~\ref{rev-period-approx}, and put
\(u=2a+1-d\), \(j=\lceil u/2\rceil\), \(s_0=\lfloor u/2\rfloor+1\).
For the corresponding simple-character groups,
\[
 \begin{split}
 H^1&=U_P^1(1+\frP_B^{s_0})(1+\frP^a),\\
 J^1&=U_P^1(1+\frP_B^{j})(1+\frP^a),
       \qquad J=P^\times J^1 ,
 \end{split}
 \qquad \frP_B^i=B\cap\frP^i .
\]
The interior group is \(P^\times(1+\frP_K^a)\), its principal
subgroup lies in \(H^1\), and \(X\) acts as a scalar in the Heisenberg extension.
\end{lemma}
\begin{proof}
The two displayed subgroups are the simple-character recursion at
the ordinary approximant \(T^{-a}x\) and the critical exponent
\(-u\) of Lemma~\ref{rev-period-approx}. Explicitly, one adds
\(\OO_P\) to the degree-\(s_0\) or degree-\(j\) part of the
approximant algebra \(B\) and its ordinary lattice of degree \(a\),
then takes principal units. Notice \(j+d-2\ge a\).

To intersect with \(\GL_2(K)\), first divide out the field
multiplier. Decompose the remaining increment into its \(K\)-linear
and \(K\)-semilinear parts. The two projections preserve lattice
depth and preserve \(B\), since conjugation by a nonrational residue
constant has eigenvalues separated by a unit and commutes with \(x\).
The linear projection of an element of \(\frP_B^j\) is a
multiplier by an element \(b+cx\in KE\) of depth at least \(j\).
Replace it by \(b+cX\); the error has degree at least \(j+d-2\ge a\).
Removing the field multiplier leaves \(1+\frP_K^a\).
Conversely both displayed factors are in the intersection. In degree
zero with trivial residue this gives \(U_P^1(1+\frP_K^a)\),
on which the simple character is scalar.

Write \(X=(1+L)x\) with \(L\in\frP^{d-2}\). For
\(U\in\frP_B^j\) put
\(V=XUX^{-1}-U=[L,U](1+L)^{-1}\). Its degree is at least \(a\).
The commutator with \(1+U\) lies in the ordinary subgroup there;
its character exponent equals
\(\tr_F(T^{-a}X V(1+U)^{-1})\).
The trace linear in \(V\) is zero by cyclicity. Before multiplying by
\(T^{-a}X\), the next term has degree at least \(2j+d-2\ge 2a-1\).
At equality its possible degree-zero trace is
\(\tr_F(T^{-a}x[L,U]U)=0\) since \(x\) commutes with
\(U\). Both replacements at this degree increase the degree by at
least \(d-2\). Every higher term has trace in \(T\OO_F\).
The remaining generators of \(J^1\) already act by scalars. Schur's
lemma on the irreducible Heisenberg representation gives the assertion.
\end{proof}

\begin{definition}[Derived Swan conductor at half-integral minimum]
\label{def:rev-period-derived-swan}
Consider the quadratic approximation \(E=F[x]\) constructed
before Lemma~\ref{rev-period-approx} at a half-integral minimum,
with \(x=X\) in the repeated-coefficient case. In its centralizer \(B^\times=\GL_2(E)\) use the derived
type after removal of the scalar determinant character contributed
by \(T^{-a}x\). Let \(R\) be the supercuspidal representation
of \(\GL_2(E)\) compactly induced from this type, with the scalar
choices made so that its Swan conductor is minimal among its
determinant-character twists over \(E\). Put
\[
 u=\frac12\Sw(R).
\]
We call \(u\) the \emph{derived Swan conductor}. The factor
\(1/2\) reflects the unramified quadratic induction of the
residual field character: a character of Swan conductor \(u\)
gives a rank-two representation of Swan conductor \(2u\)
by the ordinary integral below. In the
positive-derived branch of Lemma~\ref{rev-period-approx}, if
\(d\) is the approximation exponent for the coefficient adjusted
to the interior character as below, then
\[
 u=2a+1-d.
\]
In the repeated-coefficient branch, \(u=0\) means that \(R\)
has depth zero. Its compact type is inflated from a cuspidal
representation of \(\GL_2(k)\); the extension to the full
inducing group, including the uniformizer value, remains part of
the extended type.
\end{definition}

We specify the derived type and the order of these choices.
When the ordinary coefficient can be made repeated, use the
residual field character on \(D_*^\times=(KE)^\times\) after
removing successive scalar digits by norm characters from
\(E^\times\). That subtraction
uses only the interior character, and leaves depth zero or a
positive level with nonrational leading digit.

In the earlier window \(3\le d\le a+1\), one only needs the
derived stratum in \(B\). In particular one cannot simply assume
that the full approximant torus belongs to \(J\). Put
\(u_0=2a+1-d\), \(s=\lfloor u_0/2\rfloor+1\). For
\(\psi_E(z)=\psi_F(\partial_x(xz))\) the conductor ideal is
\(\pp_E\). Lemma~\ref{rev-period-approx} gives
\[
 \alpha=s_E(T^{-a}(X-x))
       =T^{-a}\bigl(p_X-p_*+(n_X-n_*)/x\bigr)\in D_*,
 \qquad v_{D_*}(\alpha)=-u_0.
\]
The normalized residue generates \(k_2/k\). Corrections of
degree \(1-a\) or higher leave this digit unchanged.
On \(1+\frP_B^s\) the trace identity for \(s_E\) gives exactly
the remaining ordinary character
\(1+V\mapsto\psi_E(\tr_{B/E}(\alpha V))\), where the trace
is the matrix trace over \(E\). Use the minimal unramified
quadratic stratum in \(B\) with this coefficient. Extend its
ordinary field character to \(D_*^\times\) and take the
corresponding extended maximal simple type, including the
Heisenberg space at even level. Only its Swan conductor is used
in this window.

Indeed for any positive residual level \(u_0\) with nonscalar
leading digit, twist by a character of \(E^\times\) of Swan
\(h\) and set \(n=\max(u_0,h)\), \(b=\lfloor n/2\rfloor+1\).
On \(1+\frP_B^b\) the combined trace coefficient is
\(\alpha+c\) for a scalar ordinary coefficient \(c\).
The determinant error is invisible since \(2b>n\).
Scaling by a uniformizer to power \(n\) gives an invertible
residue even at \(h=u_0\), since a scalar cannot cancel the
nonscalar digit. The inverse-character test on this group has
Fourier support
\(\alpha+c+\frP_B^{1-b}\), entirely of determinant valuation
\(-2n\) since \(n+1-b>0\). The original type integral is nonzero
and has unit determinant support. The Godement--Jacquet
equation therefore gives Swan \(2n\), since both Euler factors
are trivial. This proves minimality and \(u=u_0\) independently
of the extension choices. Thus the exponent in the extraction
argument can be computed before any comparison of local factors.

For the extraction statement, put
\[
 C=J\cap\GL_2(K),\qquad
 D=F^\times\langle X\rangle J_K^1.
\]
Write \(\lambda_D\) for the scalar action of \(D\) in the
quartic extended type \((J,\Lambda)\), verified in the proof
below. Thus
\[
 \Lambda(d)=\lambda_D(d)\id\qquad(d\in D).
\]

\begin{proposition}[Extraction of the interior type]\label{rev-period-extraction}
The interior extended type prescribed by algebraic induction is
recovered from the quartic extended type \((J,\Lambda)\) as follows.
\begin{enumerate}
\item If the ordinary coefficient is primitive, or if the derived
Swan conductor \(u\) is positive and odd, then the interior type is
\(\Lambda|_C\).
\item If \(u>0\) is even, there is a unique character
\(\chi:C\to\C^\times\) such that \(\chi|_D=\lambda_D\) and \(\chi\)
does not occur as an irreducible constituent of \(\Lambda|_C\).
This character \(\chi\) is the interior type.
\item If the ordinary coefficient is repeated and \(u=0\), exactly
two characters of \(C\) extend \(\lambda_D\) and do not occur in
\(\Lambda|_C\). Their residue characters are exchanged by Frobenius,
and they give the two Galois-conjugate interior types in the orbit
of algebraic induction.
\end{enumerate}
\end{proposition}
\begin{proof}
First fix the presentation of the simple character. We can
start from the given interior type and compute its upper lift
before reading the type back from \(\Lambda\).
For a primitive coefficient the stratum is minimal and
\(H^1=J^1=U_P^1(1+\frP^a)\), so the type is a character.
For rational leading residue write \(D_*=KE,\ \gamma=T^{-a}x\).
Let \(\Lambda_0\) be the interior character. Choose \(\chi_E\)
on \(E^\times\) giving the trace character of \(\gamma\) on
\(U_E^a\). This law is multiplicative since \(2a>2a-1\).
A last-column correction \(W\) of degree at least \(1-a\)
can realize any prescribed corestriction in \(\pp_{D_*}^{1-a}\),
since \(s_E(W)=W_{22}+W_{12}/x\) in Lemma~\ref{rev-period-approx}.

For \(3\le d\le a+1\) set \(u=2a+1-d,\ s_0=\lfloor u/2\rfloor+1\).
On \(U_{D_*}^{s_0}\) divide \(\Lambda_0(1+v)\) by
\[
 \chi_E(N_{D_*/E}(1+v))\,
       \psi_F(\tr_F((\beta-\gamma)M_v)).
\]
This subgroup lies in the interior group, since replacing
\(x\) by \(X\) on a multiplier of depth \(i\) costs degree
\(i+d-2\) and \(s_0+d-2\ge a\).
The trace term is multiplicative by \(2s_0>u\) and
corestriction. The ratio is trivial at depth \(a\) by the
ordinary law, since the quadratic norm error has depth \(2a\).
As \(2s_0\ge a\), it is represented by an additive coefficient
in \(\pp_{D_*}^{1-a}\) for \(\psi_E\circ\Tr_{D_*/E}\).
Add the corresponding \(W\) to \(\beta\). The nonscalar
digit at \(-u\) is unchanged.

If \(d\ge a+2\) or \(X=x\), the entire \(D_*^\times\) lies
in the interior group by the same estimate. Divide its character
by \(\chi_E\circ N_{D_*/E}\). The quotient is trivial at depth
\(a\). Absorb its scalar digits into \(\chi_E\) via the unramified
norm, whose last graded map is the surjective residue trace.
If the remaining Swan is \(0<u<a\), set
\(s_0=\lfloor u/2\rfloor+1\), use its ordinary coefficient
on \(U_{D_*}^{s_0}\) as \(s_E(W)\) and take
\(\beta=\gamma+W\). Its nonscalar digit gives \(d=2a+1-u\).
At \(u=0\) use \(\beta=\gamma\). The remaining tame label is
regular, since otherwise the interior character on both the
field and the ordinary group would be Frobenius invariant.
In this range where a repeated coefficient is possible,
\(u\) can also be read off before adjusting it. Indeed let
\(\sigma\) act on the \(K\)-entries in the companion basis.
The quotient \(\Lambda_0^\sigma/\Lambda_0\) is trivial on
\(1+\frP_K^a\) by the rational ordinary law. On \(D_*^\times\)
it cancels every norm character, and at a positive last digit
it replaces the nonscalar coefficient \(b\) by \(b^q-b\ne0\).
Thus its Swan there is exactly \(u\), including the tame case.
Moving the rational companion by degree \(a+1\) or higher
does not change this test, since corresponding principal
units agree modulo \(1+\frP_K^a\).
Write \(X=T^a\beta,\ P=K[X]\) for the adjusted data. The
change of \(X\) has degree at least \(a+1\). It preserves
the interior group and \(J_K^1,D\), since the relative change
of any multiplier \(b+cX\) is in \(1+\frP_K^a\). Its value
must include the ordinary character on that relative unit.

For \(u>0\) the recursion at \(-u\) prescribes on
\(1+\frP_B^{s_0}\) the character
\[
 g\longmapsto\chi_E(\det_E g)\,
        \psi_F(\tr_F((\beta-\gamma)(g-I))).
\]
The correction matches the given interior character on
\(U_{D_*}^{s_0}\), and the ordinary laws on \(1+\frP_K^a\)
agree since \(1-a+a=1\). These two checks suffice on the
intersection of \(U_P^1\) with
\((1+\frP_B^{s_0})(1+\frP^a)\). Indeed a field increment
there has depth at least \(s_0\), so replacing \(X\) by \(x\)
in it costs degree \(s_0+d-2\ge a\).
For invariance of the recursive prescription, replace
\(f\in P^\times\) by the corresponding \(f_*\in D_*^\times\)
in conjugating \(1+V\in1+\frP_B^{s_0}\). The two conjugates
differ in degree at least \(s_0+d-2\ge a\), with the same
linear trace against \(\beta\), since \(f\) centralizes
\(\beta\) and \(f_*\) centralizes \(s_E(\beta)\).
Passing to their quotient costs only terms of degree at least
\(2s_0+d-2\ge2a\) before pairing. The determinant on the
\(B\)-factor is invariant under \(f_*\). This verifies the
extension to \(U_P^1\) by the prescribed \(\Lambda_0\).
At \(u=0\) the interior principal character on \(D_*^\times\)
is already the norm pullback of \(\chi_E\).
Thus the constructed simple character restricts to the given
one. The interior lift and orbit construction of
\cite[(2.3.3), (5.7.1)]{BH14} allow this presentation.

Now Lemma~\ref{rev-period-scalar-x} applies in the positive
derived case. In the repeated case the field uniformizer is
central modulo \(J^1\) and the Heisenberg space is a line.
Consequently Proposition~\ref{rev-period-normalizer} and
\(J_K^1\subset H^1\) give the asserted scalar action on \(D\)
in all cases. Since \(C/D=k_2^\times/k^\times\), the extensions
of \(\lambda_D\) differ exactly by characters of this quotient.
For odd \(u\) the two middle groups coincide. At \(u=2j>0\) the quotient
of the two groups on the middle grade is
\(\End_k(k_2)/k_2\), identified with \(k_2\) by taking
the coefficient of Frobenius in a \(k\)-linear endomorphism.
Conjugation by \(t\in k_2^\times\) acts by \(t^{1-q}\) on this quotient;
hence every nonidentity residue class fixes only zero. Lemma
\ref{rev-period-torus} gives the single missing weight. For the
normalized Heisenberg extension it is the trivial character: the
determinant on \(\mu_K\) is one, and the product of all characters
of the odd cyclic quotient is one. Tensoring by the tame factor in
\cite[(5.7.1)]{BH14} changes this omitted weight by exactly the prescribed interior
weight.

In the repeated case \(P_0=F[X]\) and the residual group is
\(\GL_2(k)\). The simple-character recursion for this minimal
quadratic coefficient gives
\(H^1=J^1=(1+\pp_{P_0}M_2(\OO_{P_0}))
(1+\frP^a)\).
Intersecting its normalizer
\(P_0^\times\GL_2(\OO_{P_0})(1+\frP^a)\)
with the \(K\)-linear centralizer gives \(C=P^\times(1+\mathfrak
P_K^a)\) by the linear projection used in
Lemma~\ref{rev-period-scalar-x}. The reference Heisenberg character
on the nonsplit torus is Frobenius invariant and trivial on
\(k^\times\). It factors through the residue norm and is therefore
trivial, since the norm is squaring on \(k^\times\). Lemma
\ref{rev-period-green} now identifies the two omitted residue
characters. In all cases the interior simple character is the
restriction to \(J_K^1\), and
Proposition~\ref{rev-period-normalizer} gives the value at \(X\).
These data generate \(C\). Conjugating the constant field changes
the description by Frobenius as in the orbit bijection (5.8.2).
\end{proof}

\begin{proposition}[Scalar factors at half-integral minimum]\label{rev-period-scalar}
For every character \(\chi\) of \(F^\times\) the standard factor of
the scalar twist of a half-integral-minimal period-two type equals
the rank-two standard factor of
\(\Pi\otimes((\chi\circ N_{K/F})\circ\det_K)\) over \(K\).
\end{proposition}
\begin{proof}
We use the same ordinary coefficient on the four-dimensional
\(F\)-space and the two-dimensional \(K\)-space. Put \(h=\Sw\chi\)
and write \(B=\beta+c\), where \(c\in F\) represents the ordinary
coefficient of \(\chi\); take \(c=0\) at tame level. Fourier transform
in the Godement--Jacquet functional equation is taken with the trace
pairing. For the logarithmic character the trace dual of
\(\frP^i\) is \(\frP^{1-i}\). The expression over \(K\)
uses the same convention on \(\frP_K\).

Suppose \(h<a\), including \(h=0,\ a=1\).
On \(\frP^a\) the trace has valuation at least
\(\lceil a/2\rceil>h/2\), and the terms of degree at least two
in the determinant have valuation at least \(a\).
Indeed each cycle of length \(l\) in a principal minor gains at
least \(\lceil la/2\rceil\) by the lattice weights.
Thus the twist contributes the ordinary coefficient \(c\).
The same argument works over \(K\), by the norm expansion.
Take the test function on
\(1+\frP^a\) with inverse ordinary character of \(B\). Its Fourier support is
\(B+\frP^{1-a}=B(1+\frP^a)\). On this support the
two ordinary phases from the coefficient and the Fourier transform
cancel, leaving the field scalar at \(B^{-1}\), the determinant
twist \(\chi(\det_F B)^{-1}\), and \(\psi_F(\tr_F B)\).
Indeed \(B/\beta\in U_P^1\) and \(\beta=T^{-a}X\), so
Proposition~\ref{rev-period-extraction} gives precisely the same
field scalar for both types. Transitivity of determinants and traces
identifies the other two factors. Put \(r=2a-1\) and \(q_K=q^2\).
The period-two orders have indices \(q^4\) and \(q_K\) in their
maximal matrix orders, with successive radical indices \(q^8\)
and \(q_K^2\). Hence the Fourier volumes are
\(q^{4-8a}=q^{-4r}\) and \(q_K^{1-2a}=q_K^{-r}\).
The multiplicative volumes cancel by translation. As the
determinant valuations are \(-2r\) and \(-r\), respectively, this gives
\[
 q^{-4r}q^{2r(5/2-s)}
    =q^{2r(1/2-s)}
    =q_K^{-r}q_K^{r(3/2-s)} .
\]
For \(a=1\) this recovers the multiplier \(q^{1-2s}\) of
Proposition~\ref{prop:minimal-quadratic-tame-twist} in its setting.

If \(h\ge a\), perform the same transform on \(1+\frP^{h+1}\).
The Fourier support is
\(B+\frP^{-h}=B(1+\frP^h)\). This entire unit
subgroup acts by the ordinary character of \(\beta\). After removing
the endpoint factors, the integral on \(\frP^h\) has character
\[
     \chi(\det(1+Z))^{-1}\psi_F(c\,\tr_F Z).
\]
We use the same transform for the spherical principal series of four
trivial characters, twisted by \(\chi\), with scalar centre \(cI\).
The spherical coefficient is a scalar on the compact unit subgroup,
and has value one there before twisting. Since \(B/c\in U_P^1\), the
two translated balls have the same determinant weight and Haar measure.
Their complete remaining integrands coincide. Dividing by the
spherical factor thus leaves
\[
 \lambda_0(B)^{-1}\chi\bigl(\det_F B/c^4\bigr)^{-1}
          \psi_F(\tr_F\beta).
\]
Over \(K\) the identical ratio follows by norm and trace
transitivity. The determinant valuations are \(-4h\) and \(-2h\), so the spectral powers agree. The two spherical factors also agree: quadratic
unramified induction of the character \(\chi\circ N_{K/F}\)
gives \(\chi\oplus\chi\Delta_{K/F}\); both its induction constant
and the twist contributed by \(\Delta_{K/F}\) disappear on
squaring. Hence the displayed quotient retains the entire even middle Gauss factor. Unramified real twisting gives arbitrary
quasi-characters from the unitary calculation.
\end{proof}

\section{Matching unramified quadratic tests for period-two types}\runningguide{Part \thepart\quad\S\thesection\qquad Matching unramified quadratic tests for period-two types}
\label{sec:period-two-quadratic-tests}

The interior representation has a ramified quadratic type field.

\subsection{Whittaker characters and the common arithmetic factor}

The following root calculations determine the relative Whittaker
characters. For the action of a ramified uniformizer we use the
sign computed in Proposition~\ref{prop:rev-found-normalizer-sign}.

\subsubsection{Conjugation and Whittaker characters}

\begin{definition}[Period-two coordinates]
\label{def:period-two-coordinates}
Let $K/F$ be unramified quadratic in characteristic two, with
$|k|=q$.  Work in the basis $(1,t,\varpi,t\varpi)$, where $\varpi$ is
a uniformizer of a ramified quadratic extension $E/K$.
Put $n_{\varpi}=N_{E/K}(\varpi)$ and
$r_{\varpi}=\Tr_{E/K}(\varpi)$.
The norm and trace mean the determinant and trace of multiplication;
the case $r_{\varpi}=0$ is allowed.
Multiplication matrices for $K/F$ in the basis $(1,t)$ are denoted
by $M_x^{(t)}$.
Let $r_0=2j-1$ be the positive odd minimal Swan conductor.
The type coefficient and the averaging depths are
\[
 \beta=T^{-m}\diag(M_t^{(t)},M_t^{(t)})
       +T^{-j}\begin{pmatrix}0&M_{n_{\varpi}}^{(t)}\\I&M_{r_{\varpi}}^{(t)}\end{pmatrix},
 \qquad m=2\ell-1+\kappa,\quad \kappa\in\{0,1\},
\]
\[
 D=m-j\ge1,\qquad a=\ell-D,\qquad b=\ell+\kappa,
 \qquad N_{12}=E_{12},\qquad B_0=T^DN_{12}.
\]
Let $\frP$ be the radical of the opposite period-two order
$\left(\begin{smallmatrix}M_2(\OO_F)&T M_2(\OO_F)\\
M_2(\OO_F)&M_2(\OO_F)\end{smallmatrix}\right)$.
Let $v_{\mathrm{type}}$ be the normalized pointed type vector.  On
$1+\frP^{m+1}$ its character is the ordinary character
$\theta(g)=\psi_F(\tr_F(\beta(g-I)))$.
For
\[
 n_+(R)=\begin{pmatrix}I&R\\0&I\end{pmatrix},\qquad
 L_D=\begin{pmatrix}I&0\\B_0&I\end{pmatrix},\qquad
 n_R=L_Dn_+(R)L_D^{-1},
\]
the flag character is
$\psi_N(n_R)=\psi_F(\tr_F(\beta(n_R-I)))$.
The integral block changes in the Whittaker average coordinates have
already been absorbed in $R$; they preserve the full matrix quotient
and its probability measure.
\end{definition}

\begin{lemma}[Fractional coordinates for the Whittaker average]
\label{lem:period-two-fractional-whittaker-average}
The map
\begin{equation*}
 R\longmapsto \widetilde R=R(I+B_0R)^{-1}.
\end{equation*}
is a probability-preserving involution of
$T^aM_2(\OO_F)/T^bM_2(\OO_F)$.
If $\kappa=0$, the averaged vector satisfies the exact identity
\begin{equation*}
 \begin{split}
 &q^{-4(b-a)}\sum_R\psi_N(n_R)^{-1}\pi(n_R)v_{\mathrm{type}}\\
 &\qquad=q^{-4(b-a)}\sum_{\widetilde R}
 \psi_F(T^{-j}\tr_F\widetilde R)^{-1}
 \pi(n_+(\widetilde R))v_{\mathrm{type}}.
 \end{split}
\end{equation*}
This includes negative averaging depth $a$.

If $\kappa=1$, put
$R_0=\overline{T^{-a}\widetilde R}\in M_2(k)$ and
\[
 K_{R_0}=\diag(R_0N_{12},N_{12}R_0),\qquad
 \omega_{\mathrm{frac}}(R_0)=\Psi\!\left(
 \tr(M_{\bar t}^{(t)}R_0N_{12}R_0N_{12})
 +\tr(R_0N_{12}R_0)\right).
\]
Here $\Psi$ is the residue character of $\psi_F$.
Let $\mathsf D_{\mathrm{mid}}(K_{R_0})$ be the middle operator, normalized
by division by the ordinary trace factor.  Then the averaged vector for even $m$ is
\begin{equation}
 q^{-4(b-a)}\sum_{\widetilde R}
 \psi_F(T^{-j}\tr_F\widetilde R)^{-1}
 \omega_{\mathrm{frac}}(R_0)\,
 \pi(n_+(\widetilde R))\mathsf D_{\mathrm{mid}}(K_{R_0})v_{\mathrm{type}}.
 \label{eq:period-two-even-whittaker-coefficient}
\end{equation}
In particular the middle operator is on the right of the upper-root
operator, and its complete quadratic refinement is retained.
\end{lemma}

\begin{proof}
First we identify the omitted digits on the pointed line.
With \(A=T^m\beta=t+T^D\varpi\), the first two columns of the
cyclic flag in the split basis are \(\binom{I}{B_0}\).
For \(g(Z)=(Z-t)(Z-t^\sigma)\) one has
\(T^{-D}g(A)=\varpi(t+t^\sigma+T^D\varpi)\), a uniformizer.
Thus the integral basis with last two columns
\(T^{-D}g(A),T^{-D}Ag(A)\) has change matrix
\(L_D\left(\begin{smallmatrix}I&*\\0&H\end{smallmatrix}\right)\)
with \(H\in\GL_2(\OO_F)\). Conjugating the upper block by
the triangular factor merely replaces its parameter \(Y\) by
\(YH^{-1}\). This identifies the average with
\eqref{eq:period-two-low-projection}.

For \(Y\in T^bM_2(\OO_F)\) the increment in \(n_+(Y)\) has
grade at least \(2b-1=m+\kappa\). For odd \(m\) this need
not reach the ordinary group. But \(n_Y\) is in the original
upper subgroup and in \(J^1\), so acts on the pointed line by
its generic character by Lemma~\ref{lem:integral-period-two-companion-vector}.
For even \(m\) this follows already from the ordinary law.
Hence the character-weighted summand is independent of the
lift of \(R\), by \(n_{R+Y}=n_R n_Y\). No product of
two unrestricted negative-depth parameters occurs here.

Since $D+a=\ell>0$, all inverses below exist.  Direct multiplication
gives
\[
 n_R=n_+(\widetilde R)b_R^{\mathrm{frac}},\qquad
 b_R^{\mathrm{frac}}=\begin{pmatrix}
 (I+RB_0)^{-1}&0\\B_0RB_0&I+B_0R
 \end{pmatrix}.
\]
The inverse of the fractional map is the same map in characteristic
two.  Its difference formula shows that changing $R$ by a matrix of
depth $b$ changes $\widetilde R$ by that same matrix modulo depth
$b+\ell$.  It therefore induces a bijection on the finite quotient in the statement, with no change in its probability weight.
This assertion concerns the full matrix quotient: the map need not
preserve its $K$-linear summand.

The diagonal increments of $b_R^{\mathrm{frac}}$ have depth $\ell$, its upper-right
block is zero, and its lower-left block has depth $D+\ell$.
For odd $m$ it belongs to $1+\frP^{m+1}$.
For even $m$ its class modulo $1+\frP^{m+1}$ is precisely
$K_{R_0}$.  Thus
\[
 \pi(b_R^{\mathrm{frac}})v_{\mathrm{type}}=
 \psi_F(\tr_F(\beta(b_R^{\mathrm{frac}}-I)))
 \mathsf D_{\mathrm{mid}}(K_{R_0})v_{\mathrm{type}}
\]
in the even case, with the normalized middle factor replaced by $1$
in the odd case.  The inverse in the upper-left block is not
linearized in this ordinary factor.

The only difference between the averaging character and these two
ordered factors is
\[
 \tr_F\bigl(\beta(n_+(\widetilde R)-I)(b_R^{\mathrm{frac}}-I)\bigr)
 =T^{-m}\tr_F(M_t^{(t)}\widetilde R B_0RB_0)
   +T^{-j}\tr_F(\widetilde R B_0R).
\]
The two numerator depths are at least $2\ell$ and $2\ell-D$, respectively.
Their lower bounds exceed the poles by one for odd $m$, proving the fractional-coordinate identity for odd $m$.
For even $m$ these lower bounds equal the poles.  The residue is exactly the
exponent defining $\omega_{\mathrm{frac}}(R_0)$; all higher digits are invisible.
This proves \eqref{eq:period-two-even-whittaker-coefficient}.
\end{proof}

The fractional change of variables also changes the Whittaker
character on the left.  The next lemma compares the relative
characters while retaining the fixed representation operator.

\begin{lemma}[Relative Whittaker characters]
\label{lem:period-two-relative-left-flag}
We use the coordinates of Definition~\ref{def:period-two-coordinates}.
Assume $j\leq h<m$ and put
\[
 c_0=h-j,\qquad \delta=m-h=D-c_0>0.
\]
Let
\[
 g=M_{e_L}^{-1}\diag_K({\varkappa},1),\qquad
 e_L=v+T^{c_0}\varpi,\qquad {\varkappa},v\in\OO_K^\times.
\]
Here $M_{e_L}$ is multiplication on $E$ in the $K$-basis
$(1,\varpi)$, embedded using $M_x^{(t)}$.
Retain the original column restriction
\begin{equation*}
 v_K({\varkappa}-1)\geq i_0,\qquad i_0=\max(0,\ell-2\delta).
\end{equation*}
We use the affine averaging coordinate
\[
 R=R_{\mathrm{base}}+M_{\beta_v({\varkappa}^{-1}-1)}^{(t)},\qquad
 \beta_v=T^{-c_0}v,\qquad v(R_{\mathrm{base}})\geq a,
\]
or its unshifted specialization.  We use the unit lower
Schur chart
\[
 gn_+(R)=n_+(Q_R)b_R,\qquad
 b_R=\begin{pmatrix}E_R&0\\C_g&H_R\end{pmatrix},
 \quad v(C_g)=c_0,\quad E_R,H_R\in\GL_2(\OO_F).
\]
Suppose that the averaging coordinate satisfies the support condition
\(v(Q_R)\geq-c_0\).
In every ordinary late layer \(v(Z)\geq b-c_0\), the weighted
Schur character computed with the flag \(L_DNL_D^{-1}\)
equals the character computed in the \(K\)-linear Schur coordinates.  In particular the retained high semilinear pairing
is unchanged.

This assertion concerns the relative character of a late
translation.  The fixed representation operator is retained; it is not replaced by
the restriction of a global \(K\)-Whittaker functional.  For
\(\kappa=1\), the remaining middle layer is excluded from the
ordinary assertion.
\end{lemma}

\begin{proof}
Put $\beta'=L_D^{-1}\beta L_D$; the character on the conjugate
roots is $\psi_N(n_R)=\psi_F(\tr_F(\beta'_{21}R))$.
For \(v(\mathsf Q)\geq-c_0\), define
\[
 f(\mathsf Q)=\mathsf Q(I+B_0\mathsf Q)^{-1},\quad
 P=(I+\mathsf QB_0)^{-1},\quad S=I+B_0\mathsf Q,\quad
 d(\mathsf Q)=\begin{pmatrix}P&0\\B_0(I+P)&S\end{pmatrix}.
\]
The inverses exist since \(D-c_0=\delta>0\).  Direct
multiplication gives the exact factorization
\begin{equation*}
 n_+(\mathsf Q)=n_{f(\mathsf Q)}d(\mathsf Q),\qquad
 gn_+(R)=n_{f(Q_R)}d(Q_R)b_R.
\end{equation*}
The factor \(d(Q_R)\) can be shallow and is retained.  The argument
uses the operator \(\pi(d(Q_R)b_R)\) on the fixed pointed vector; it does not require this group element to belong to the
inducing subgroup.

Put \(\mathsf Q'=\mathsf Q+\mathsf V\) and \(P'=(I+\mathsf Q'B_0)^{-1}\).
The relative factor is exactly
\begin{equation}
 d(\mathsf Q)^{-1}d(\mathsf Q')=
 \begin{pmatrix}
 I+\mathsf VB_0P'&0\\
 S^{-1}B_0 \mathsf VB_0P'&I+S^{-1}B_0\mathsf V
 \end{pmatrix}.
 \label{eq:period-two-left-relative-factor}
\end{equation}
The Schur difference \(\mathsf V=Q_{R+Z}-Q_R\) has depth at least
\(b-c_0\).  Thus the two diagonal increments in
\eqref{eq:period-two-left-relative-factor} have depth at least
\(b+\delta\), and the lower increment has depth at least
\(b+D+\delta\).  Its conjugate by the integral \(b_R\) lies
in the ordinary subgroup.  The fixed factor can therefore
remain unevaluated while its relative correction is evaluated
by the ordinary character.

Set \(\widetilde B_0=S^{-1}B_0=B_0P\) and
\(\beta_b=b_R\beta b_R^{-1}\).
Since \(df_{\mathsf Q}(\mathsf V)=P\mathsf VS^{-1}\), the correction to the Schur character in the basis
\((1,t,\varpi,t\varpi)\) has coefficient
\begin{equation}
 \mathcal T_R=
 S^{-1}\beta'_{21}P-\beta_{21}
 +\widetilde B_0(\beta_b)_{11}
 +(\beta_b)_{22}\widetilde B_0
 +\widetilde B_0(\beta_b)_{12}\widetilde B_0
 \label{eq:period-two-left-character-coefficient}
\end{equation}
against \(\mathsf V\).  This includes both the generic character and
the ordinary relative factor.  The next fractional term has
remaining valuation at least
\(2v(\mathsf V)+D-j\geq1+\kappa+2\delta\); the next relative
diagonal term has the same lower bound after the pole \(m\).
Hence \eqref{eq:period-two-left-character-coefficient} evaluates the product of the generic and ordinary characters on the averaging subgroup.

At a \(K\)-linear averaging point all four Schur blocks commute
with \(M_t^{(t)}\).  The high part of
\eqref{eq:period-two-left-character-coefficient} is then
\[
 T^{-m}\bigl(S^{-1}[B_0,M_t^{(t)}]P+
                       [\widetilde B_0,M_t^{(t)}]\bigr)=0.
\]
This is exact: use \(P+I=\mathsf Q\widetilde B_0\),
\(S^{-1}+I=\widetilde B_0\mathsf Q\), and \([\mathsf Q,M_t^{(t)}]=0\).
For a semilinear displacement put \(\mathcal X_R=[R,M_t^{(t)}]\).
Because \(g\) is \(K\)-linear, the remaining high coefficient,
before its factor \(T^{-m}\), is
\begin{equation*}
 \widetilde B_0 E_R\mathcal X_R H_R^{-1}C_gE_R^{-1}
 +C_g\mathcal X_R H_R^{-1}\widetilde B_0
 +\widetilde B_0 E_R\mathcal X_R H_R^{-1}\widetilde B_0 .
\end{equation*}
The affine shift is \(K\)-linear, so the semilinear part
\(Y\) still has depth at least \(a\).
In every late layer the first two terms have remaining
valuation at least
\[
 D+c_0+a+(b-c_0)-m=1,
\]
and the last is deeper by \(\delta\).
At a paired layer \(2c_0+v(Y)+v(Z)=m\), the sharper
first bound is \(\delta>0\).
The identity is exact, with unit inverse blocks retained;
no expansion about a scalar inverse is needed.
Thus the high alternating pairing is unchanged.

It remains to check the low coefficient, including its fixed
unit term.  At a \(K\)-linear averaging point write
\[
 R=M_{s_R}^{(t)},\qquad Q_R=M_{q_R}^{(t)},\qquad
 C_gH_R^{-1}=M_{u_R}^{(t)},\qquad E_RH_R^{-1}=M_{w_R}^{(t)}.
\]
Substitution into
\eqref{eq:period-two-left-character-coefficient} gives exactly
\begin{equation}
 T^{-j}\left(
 [\widetilde B_0,M_{q_R+n_{\varpi}u_R}^{(t)}]
 +\widetilde B_0M_{q_R^2+r_{\varpi}q_R+n_{\varpi}(1+w_R)}^{(t)}
                  \widetilde B_0\right).
 \label{eq:period-two-left-low-remainder}
\end{equation}
Writing \(\mathrm{den}=v+{\varkappa}T^{c_0}s_R\), a unit on this chart,
the two coefficients are
\[
 q_R+n_{\varpi}u_R=
 \frac{(v+T^{c_0}r_{\varpi}){\varkappa}s_R+T^{c_0}n_{\varpi}(1+{\varkappa})}
      {\mathrm{den}},
 \qquad
 w_R=\frac{{\varkappa}N(e_L)}{\mathrm{den}^2},
\]
\[
 q_R^2+r_{\varpi}q_R+n_{\varpi}(1+w_R)
 =w_R\bigl({\varkappa}s_R^2+r_{\varpi}s_R+n_{\varpi}(1+{\varkappa}^{-1})\bigr).
\]
First take the unshifted \(R_{\mathrm{base}}\).  After multiplication by
the late \(\mathsf V\), the variable and fixed-unit parts have respective
remaining valuations at least
\[
 \delta+1,\qquad
 J_0:=D+b-j+1+i_0=3\ell+2\kappa-2j+i_0.
\]
Here \(J_0\geq2\): if \(i_0>0\), then
\(J_0=2(h-j)+2\); otherwise
\(2h\leq3\ell-2+2\kappa\) and \(j\leq h\) give the result.
The three terms in the second coefficient have remaining
valuations at least
\[
 3\ell+\kappa-h,\qquad D+\delta+2,\qquad J_0+\delta,
\]
all positive.

The affine shift has depth at least \(i_0-c_0\).
Its new contribution to the first coefficient has remaining
valuation at least
\[
 J_{\mathrm{aff}}=m+b-2h+i_0
 =1-\ell+2\delta+\max(0,\ell-2\delta)\geq1.
\]
The shift-square term in the second coefficient has bound
\[
 2m+b-3h+2i_0
 =1-\ell+3\delta+2\max(0,\ell-2\delta)
 \geq1+\frac{\ell}{2}>0.
\]
The \(r_{\varpi}\)-times-shift term has bound
\(D+J_{\mathrm{aff}}+1\); any mixed variable--shift product
has bound \(2\delta+1+i_0\).
Consequently the affine averaging coordinate, with its prescribed
orientation, gives the same vanishing.

When \(a+c_0\le0\), removing \(Y\) might leave the unit
Schur chart. In that range use the full expression
\eqref{eq:period-two-left-character-coefficient} directly.
The low part after cancellation of \(T^{-j}I\) has valuation
at least \(D-c_0-j\), since \(P-I,S-I\) have depth
\(D-c_0\) and \(b_R^{\pm1}\) are integral. Pairing with
\(\mathsf V\) leaves at least \(1-\ell+2\delta>0\), as
\(\delta\ge\ell\). If \(a+c_0>0\), removing \(Y\) preserves
the unit chart since \(C_gY\) has positive depth.
The change of the low coefficient caused by a semilinear
\(Y\) then has valuation at least
\(D+v(Y)-j\).  Paired with \(Z\), this gains at least
\[
 D+a+(b-c_0)-j=\delta+1>0
\]
throughout the late range; at a critical paired layer the
bound is \(2\delta>0\).
This bound follows from the exact inverse-difference
identity on the unit Schur chart; the inverse blocks remain
integral.

Every correction in
\eqref{eq:period-two-left-character-coefficient} is therefore
invisible.  The exact representation operator attached to
\(d(Q_R)b_R\) has remained fixed throughout the comparison,
so no scalar is inferred from an intertwining dimension and
no global restriction of Whittaker models is used.
\end{proof}

\begin{corollary}[Local \(K\)-root equivariance]
\label{cor:period-two-local-k-root-row}
Keep the original column bound and put
\[
 n=\lfloor h/2\rfloor,\qquad d_{\mathrm{root}}=j-n,\qquad
 \psi_0(x)=\psi_K(T^{-j}x).
\]
Let \(w\) be a vector on which the ordinary group
\(1+T^bM_4(\OO_F)\) acts by the character defined by
\(\beta\), and let \(W_w\) use the quartic Whittaker
functional.  For \(q_{\varkappa}\in K\) satisfying
\(v(q_{\varkappa})\geq i_0-c_0\), set
\[
 F_w({\varkappa})=W_w\bigl(n_+(M_{q_{\varkappa}}^{(t)})\diag_K(1,{\varkappa})\bigr).
\]
Then, for every \(R\in T^{d_{\mathrm{root}}}\OO_K\),
\begin{equation*}
 W_w\bigl(n_+(M_{q_{\varkappa}+R/{\varkappa}}^{(t)})\diag_K(1,{\varkappa})\bigr)
   =\psi_0(R/{\varkappa})F_w({\varkappa}).
\end{equation*}
In particular this applies to
\(q_{\varkappa}=(1-{\varkappa}^{-1})(\beta_v+\mathcal P_\pi)\) with
\(\mathcal P_\pi\in\OO_K\).
No value or support of the fixed coefficient \(F_w({\varkappa})\) is
asserted by the corollary.
\end{corollary}

\begin{proof}
Here the lower Schur block is
\(\diag_K(1,{\varkappa})\), so \(C_g=0\),
\(E/H={\varkappa}^{-1}\), and the varying upper root is \(K\)-linear.
The relative factor
\eqref{eq:period-two-left-relative-factor} is ordinary because
\[
 D+d_{\mathrm{root}}=m-n\geq b.
\]
Both nonlinear remainders have remaining valuation at least
\(m-2n>0\).  The high part of the character correction
vanishes exactly, as in the proof of the lemma.

For \(K\)-linear \(\mathsf Q\) and increment \(\mathsf V\), cyclicity gives
\[
 \tr_F([\widetilde B_0,\mathsf Q]\mathsf V)
   =\tr_F(\widetilde B_0[\mathsf Q,\mathsf V])=0.
\]
This proves the vanishing of the first term of
\eqref{eq:period-two-left-low-remainder} without a
valuation estimate.

In its second term, the worst fixed quadratic contribution
has remaining valuation at least
\[
 2\delta+2i_0-n\geq\ell-n\geq1.
\]
The terms containing \(r_{\varpi}q_{\varkappa}\) or \(n_{\varpi}(1+{\varkappa}^{-1})\)
have bounds at least
\(2\delta+i_0+1-n\geq\ell-n+1\).
The varying \(R^2\) and \(r_{\varpi}R\) terms have bounds
\(2m-3n>0\) and \(D+m-2n+1>0\), respectively.
Thus the complete relative flag correction is trivial.
Only the upper-root character
\(\psi_0(R/{\varkappa})\) remains.
The factor at \(R=0\) stays as the coefficient
\(F_w({\varkappa})\), proving the asserted local $K$-root equivariance.
\end{proof}

\subsubsection{The common conductor and Weil factor}
\label{subsec:rev-found-regular-trace}

Use the period-two data of
Definitions~\ref{def:integral-quartic-pairs}(2)
and~\ref{def:matching-quadratic-families}(2). Thus
\[
 \Pi=\Pi_0\otimes(\xi\circ\det_K),\qquad
 \eta=\xi^{-1}\zeta,\qquad
 r_0=\Sw(\Pi_0),\quad m=\Sw(\xi),\quad h=\Sw(\zeta).
\]
The integer \(r_0\) is positive and odd, \(r_0<2m\), and \(h<m\).
Let \(E/K,\beta_0,\lambda_0\) be the type field, minimal parameter
and field character of \(\Pi_0\). Choose ordinary coefficients
\(C,V\) for \(\xi,\zeta\), taking \(V=0\) for \(h=0\).
Put
\[
 \begin{gathered}
 \xi_E=\lambda_0(\xi\circ N_{E/K}),\qquad
 A=T^m(C+\beta_0),\quad X=T^m(C+V),\quad p_X=X+X^\sigma,\\
 g_m(Z)=(Z-X)(Z-X^\sigma),\qquad \Phi(Z)=N_{E/F}(Z-A),\\
 \rho=g_m(A),\quad B_\Phi=\Phi(X),\qquad
 w=\max\{r_0/2,h\},\quad s_0=2(m-w).
 \end{gathered}
\]
Since \(\overline{T^m C}\notin k\), the element \(p_X\) is a unit.
The two terms \(\beta_0,V\) have distinct valuations, so
\(v_E(A-X)=s_0\), whereas \(A-X^\sigma\) is a unit.
Consequently \(v_E(\rho)=v_K(B_\Phi)=s_0\).

\emph{Conductors.}
Write \(\Sigma_0=\rec_{2,K}(\Pi_0)\) and
\(\chi_\Delta=\xi/\xi^\sigma\). By Mackey decomposition the tensor
parameter is the sum of the inductions from \(K\) of
\[
 \Sigma_0\otimes\zeta,\qquad
 \Sigma_0\otimes(\chi_\Delta\zeta^\sigma).
\]
Their breaks are \(w\) and \(m\), respectively. Indeed
\(2h\ne r_0\) and \(\Sw(\chi_\Delta)=m\) by the leading residue
condition. Unramified induction doubles each Swan conductor, giving
\(4(w+m)\) over \(F\). Neither summand has inertia invariants.
On the automorphic side the supercuspidal ranks are unequal, so
both Euler factors and their duals are one.

For the automorphic conductor apply the calculation in the
proof of Lemma~\ref{lem:absorbed-pair-conductor} with
\(e=2,\ r=\max(r_0,2h)\). Thus the distance to the contragredient
test is \(r/2=w\). The quadratic test is minimal at level \(m\),
so the volume calculation of \S\ref{sec:normal} gives the same
Swan conductor \(8(m+w)/2\).

\emph{Central value.}
Put \(C_\Delta=C+C^\sigma\), \(D_2=C_\Delta+V^\sigma\),
\(\chi_2=\chi_\Delta\zeta^\sigma\), and set
\[
 z_1=\beta_0+V,\qquad z_2=\beta_0+D_2,\qquad
 N_i=N_{E/K}(z_i),\qquad
 \mathcal B(\chi,c)=\chi(c)\eps_K(1/2,\chi,\psi_K).
\]
The induction constants have total exponent four and product one.
Apply Lemmas~\ref{lem:quadratic-low-scalar-gj}
and~\ref{lem:quadratic-high-scalar-gj} over \(K\), using the
rank-two correspondence. The two trace signs cancel. At \(\psi_F\)
the central Weil factor is therefore
\[
 \lambda_0(z_1z_2)^{-1}\zeta(N_1)^{-1}\chi_2(N_2)^{-1}
 \mathcal B(\chi_2,D_2)^2\,\mathcal E_\zeta,\qquad
 \mathcal E_\zeta=
 \begin{cases}
 1,&2h<r_0,\\
 \mathcal B(\zeta,V)^2,&r_0<2h .
 \end{cases}
\]
Here \(D_2\) is an ordinary coefficient for \(\chi_2\) since
additive characters have order at most two.
We have \(\mathcal B(\chi_2,D_2)^2=1\). For odd \(m\) this follows
from the one-term Tate sum. For \(m=2\ell\), the character
\(\zeta^\sigma\) is ordinary on \(U_K^\ell\) since \(h<m\).
Its linear term cancels the shift \(V^\sigma\) in the middle sum,
so the square equals \(\mathcal B(\chi_\Delta,C_\Delta)^2\).
This is one by the Tate functional equation, since
\(\chi_\Delta^\sigma=\chi_\Delta^{-1}\),
\(\chi_\Delta|_{F^\times}=1\) and
\(\psi_K^\sigma=\psi_K=\psi_K^{-1}\).

If \(r_0<2h\) and \(h\) is odd, the one-term sum gives
\(\mathcal E_\zeta=1\). For \(r_0<2h\) and \(h\) even,
write \(V=T^{-h}v\). With the notation of
Proposition~\ref{prop:period-two-core-unit-contraction},
the middle Tate sum, up to an additive sign, is
\(Q^{-1/2}\sum_x\mathcal Q_\zeta(x)\), where \(Q=q^2\).
In its square put the two arguments equal to \(x,x+z\).
The refinement law and orthogonality give
\[
 \mathcal E_\zeta=Q^{-1}\sum_{x,z\in k_2}
 \mathcal Q_\zeta(z)b_v(x,x)b_v(x,z)
 =\mathcal Q_\zeta(\tau_v).
\]
This uses only the definition of the refinement.

Finally \(\rho=T^{2m}z_1z_2\) and
\(B_\Phi=T^{4m}N_1N_2^\sigma\). Using \(\eta=\xi^{-1}\zeta\)
and changing from \(\psi_F\) to \(\psi_m\) gives
\[
 \Delta_W=\xi_E(\rho)^{-1}\eta(B_\Phi)^{-1}\mathcal E_\zeta .
\]
Indeed the change of character contributes
\(\xi_E(T)^{-2m}\eta(T)^{-4m}\).
No induction description of \(\Sigma_0\) from \(E\) is needed.

\emph{Reduction to the automorphic central value.}
For \(b_\psi\in F^\times\), the common determinant character is
\[
 \omega_\pi(b_\psi)^2\omega_{\tau_\eta}(b_\psi)^4
   =\lambda_0(b_\psi)^2\zeta(b_\psi)^4.
\]
Since \(8m-4(w+m)=2s_0\), the factor at spectral parameter \(s\)
and \(\psi_m(b_\psi\,\cdot)\) on either side is its value at
\((1/2,\psi_m)\) multiplied by
\[
 \lambda_0(b_\psi)^2\zeta(b_\psi)^4
 |b_\psi|_F^{8(s-1/2)}q^{2s_0(s-1/2)}.
\]
It remains to prove \(\Delta_A=\Delta_W\) for the automorphic
central value. The three ranges are \(2h<r_0<m\),
\(2h<r_0\) with \(m\le r_0<2m\), and \(r_0<2h\).

\emph{The common integral reduction.}
Write \(m=2\ell-1+\kappa\) with \(\kappa\in\{0,1\}\),
and put \(b=\ell+\kappa\). Use the bases \((1,A,\rho,A\rho)\)
and \((1,X)\) in \eqref{rev-unr-jpss} with \(\psi_m\).
By Lemmas~\ref{lem:integral-period-two-companion-vector}
and~\ref{lem:companion-vector-independence} the quartic vector has
its ordinary and upper laws at depths \(b,\ell\) in this flag,
including the shift from \(T^m C\) to \(X\).
Use the opposite generic weight of the quadratic type as in
Lemma~\ref{lem:quadratic-companion-projector}. Its compact
Whittaker function is supported in
\(N_2 M_{K^\times}\mathsf K_\ell^{(2)}\), since \(\bar X\notin k\).
The upper-left block of \(M_A\) is exactly \(M_X\).
The original integral therefore has value \eqref{rev-unr-original}.
Indeed the right upper law gives \((0,1)g\equiv(0,1)\bmod T^b\),
which removes the field multiplier modulo \(\mathsf K_\ell^{(2)}\).
For even \(m\) the commutator with the upper root of depth \(\ell\)
then removes the remaining diagonal digit as in the proof of
\eqref{rev-unr-original}.

For the dual integral take \(\delta=1\) in
\eqref{rev-unr-polynomial}. The lower blocks of depth \(b\)
with second row zero give \(c\in T^\ell\OO_F^2\)
as in Lemma~\ref{rev-unr-column}. The column acts trivially
there and has self-dual volume \(q^{m+1-2\ell}=q^\kappa\).
Using all lower blocks at \(c=0\) gives
\[
 g^{-1}e_1\equiv M_{B_\Phi}e_1\pmod{T^\ell\OO_F^2}.
\]
For \(s_0\ge\ell\) this does not determine the determinant shell.
Instead compare coefficients of \(q^s\) in the functional equation.
The original integral is constant and the spectral multiplier for
\(\psi_m\) is \(q^{2s_0(s-1/2)}\). Hence every integrated
coefficient except that with \(v_F(\det g)=-2s_0\) vanishes.

On this shell take \(g=T^{-s_0}j'\) with
\(j'\in M_{\OO_K^\times}\mathsf K_\ell^{(2)}\). The central
and determinant factors at \(s=1/2\) are
\(\omega_{\tau_\eta}(T)^{-s_0}\) and \(q^{s_0}\).
The two ordinary characters cancel on right translation by
\(\mathsf K_b^{(2)}\), since \(P(gk)=P(g)\diag(k,I_2)\).
Each such cell on the left quotient has the volume in
\eqref{rev-unr-original}, by right invariance and normalization
of \(\mathsf K_b^{(2)}\) by \(j'\). In even parity, for each
unit modulo \(U_K^\ell\), the middle matrices form a quotient
of \(M_2(k)\) by the conjugate of the upper-root line.
This gives \(q^3\) equal-volume cells. The paired character on
the line is trivial by left generic equivariance.

\subsection{The rank-two functional equation and principal units}

\subsubsection{The two parities of the scalar conductor}

\begin{proposition}[Odd scalar conductor below the minimal break]
\label{prop:odd-order-two-adjacent}
Use the matching data and coefficients of
\S\ref{subsec:rev-found-regular-trace}, in particular
\(\overline{T^m C}\in k_2\setminus k\). Suppose
\[
  2h<r_0<m,\qquad m=2\ell-1.
\]
The canonical quartic candidate and matching quadratic test satisfy
the local-factor comparison.  At the central point, with
$\psi_m$, their Rankin--Selberg factor is
\begin{equation}
 \Delta_A=\xi_E(\rho)^{-1}\eta(B_\Phi)^{-1}.
 \label{eq:adjacent-odd-final-factor}
\end{equation}
\end{proposition}

\begin{proof}
Put $Q=q^2$ and
\begin{equation*}
 j=(r_0+1)/2,\qquad D=m-j,\qquad s=s_0=2D+1,\qquad
 a=\ell-D\leq0.
\end{equation*}
For the companion calculation set $p_X=X+X^\sigma$ and
\begin{equation}
 \varpi_E=T^{-D}\rho,\qquad
 \boldsymbol\Pi=M_{\varpi_E}
 =\begin{pmatrix}0&N_\varpi\\1&P_\varpi\end{pmatrix}.
 \label{eq:adjacent-odd-parameters}
\end{equation}
Here $v_K(N_\varpi)=1$, $P_\varpi\in T\OO_K$, and
$v_K(B_\Phi)=s$.
Fix the canonical local normalizer extension with its negative
uniformizer lift.

We use the type groups and compact vector of
Lemma~\ref{lem:integral-period-two-companion-vector} with these
parameters. Its ordinary projector is
\eqref{eq:adjacent-odd-projection}, valid also at \(a\le0\).

The original test unit is
\[
 u_{\mathrm{test}}=(T^s/B_\Phi)\,{\varkappa}.
\]
Let \(C_1\) carry the integral flag basis to split coordinates
\((1,X,\varpi_E,X\varpi_E)\). Here
\(C_1\in1+\frP^s\), since \(v_E(A-X)=s\)
and \(m-h\ge D+1\).
Put \(B=C_1^{-1}\boldsymbol\Pi^{-1}C_1\).
After removing a left root of trivial generic character the
companion transport gives
\[
       T^{-D} B\diag(M_{\varkappa},I)n_+(Z)
\]
with weight \(\eta(T^s/B_\Phi)\eta(\varkappa)\).
We first test support in the flag basis. Its type subgroup is
still \(J_4\) since \(s>m\) and \(C_1\in J_4\).

The field component has valuation \(-1\), so support requires
\(B\diag(M_{\varkappa},I)n_+(Z)=nBH\) for a flag unipotent
\(n\) and a type unit \(H\). The block \(TB_{21}\) is integral
invertible and \(B_{22}\) is integral by translation of the
chain. The same holds for \(BH\), since \(H_{11}\) is a unit
and \(H_{12}\) has positive depth. Comparing lower left blocks
makes \(n_{22}\) integral. Comparing lower right blocks then
forces \(Z\in TM_2(\OO_F)\). These two deductions allow an
additional invertible middle factor on the first diagonal.

Now \(x=\boldsymbol\Pi^{-1}\diag(M_{\varkappa},I)n_+(Z)\)
normalizes the order. Since \(B\boldsymbol\Pi\in1+\frP^s\),
the original matrix and \(x\) differ on the right by an element
of \(1+\frP^s\). Thus we may test \(x=n\boldsymbol\Pi^{-1}H\)
for support, with a possibly different type unit \(H\).

Conjugating the flag factor by \(\boldsymbol\Pi\) gives
a block lower triangular matrix with diagonal
\(M_{N_\varpi}n_{22}M_{N_\varpi}^{-1},n_{11}\), where
\(n_{ii}\) are the two diagonal unipotents of the flag.
In the product of this matrix with \(H\), the upper blocks
are \(M_{\varkappa}, M_{\varkappa}Z\). Thus
\(Z=H_{11}^{-1}H_{12}\). Modulo \(\frP^m\) the blocks of \(H\)
are \(K\)-linear, and \(H_{11}\) is a unit. In particular the
upper block is a multiplier modulo \(T^\ell\).
Also \(M_{N_\varpi}n_{22}M_{N_\varpi}^{-1}=M_{\varkappa}H_{11}^{-1}\)
and \(n_{11}^{-1}=H_{22}-H_{21}H_{11}^{-1}H_{12}\).
These are multipliers modulo \(T^\ell\), since \(H_{12}\)
has positive depth. The two unipotents fix the primitive vectors
\(N_\varpi/T\) and \(1\), respectively. A multiplier fixing
a primitive vector is the identity to this precision. Hence \(H_{22}\)
has residue one by the second formula. The two diagonal
residues of a type unit coincide, so the first formula gives
\(\bar\varkappa=1\).
Consequently
\begin{equation*}
 Z\in\{M_z:z\in T\OO_K\}
       \pmod{T^\ell M_2}.
\end{equation*}
All nonpositive root digits and all remaining semilinear digits have
therefore vanished by support.

For the values, the ordinary character of \(1+\frP^s\)
is invariant under every \(K\)-linear chain translation \(g\):
the dominant scalar commutes with \(g\), and
\((\beta_0-g\beta_0g^{-1})\frP^s\subset\frP^{s-r_0}\)
has positive grade as \(s-r_0=2(m-r_0)>0\).
This character thus kills \(B\boldsymbol\Pi\), and also its
conjugate by \(x\) on the retained \(K\)-linear representatives.
A middle increment at grade \(m\) leaves this argument unchanged,
since \(s+m>2m\). On \(J_4\) the flag basis change has scalar
action on the type, hence does not change its matrix coefficients.

On the retained \(K\)-linear chart write
\(h=\diag({\varkappa},1)n(z)\), with
\({\varkappa}\in U_K^1\) and \(z\in T\OO_K\). The preceding
factorization gives the identity of characteristic functions
\begin{equation}
 \mathbf1_{N_4J_4}(\boldsymbol\Pi^{-1}h)
 =\mathbf1_{N_KJ_K}(\boldsymbol\Pi^{-1}h).
 \label{eq:adjacent-odd-averaging-cosets}
\end{equation}
Indeed, after conjugating by \(\boldsymbol\Pi\), extract the
\(K\)-linear lower root \(n_-^K(v)\) modulo \(\frP^m\).
The remaining deep flag factor is in \(J_4\), and
\(n_-^K(v)^{-1}h\in J_4\cap\GL_2(K)=J_K\).
We use the exact identity
\(\boldsymbol\Pi^{-1}n_-^K(v)\boldsymbol\Pi
 =n_+^K(N_\varpi v)\).
The resulting interior type factor is principal; it lies in \(H_4^1\),
so its outer action is trivial and its scalar is the field quasi-character.  This proves the identity of normalized Whittaker coefficients, including
its character.

The complete upper normalizer is
\eqref{eq:adjacent-odd-normalizer}. Its normalized generic vector
is the constant function \(q^{-1}\), and its coefficient at the
inverse uniformizer is \(-q^{-1}\).

Let \(W_{\min}\) be the normalized compact-type Whittaker coefficient of \(\Pi_0\), for
\[
 \psi_{\mathrm{adj}}(z)=\psi_K(T^{-j}p_X^{-1}z).
\]
The root projector is
\[
 \mathcal P_\ell=
 Q^{-(\ell-1)}
 \sum_{z\in T\OO_K/T^\ell\OO_K}
       \psi_{\mathrm{adj}}(-z)\Pi_0(n(z)).
\]
Equations \eqref{eq:adjacent-odd-projection}--%
\eqref{eq:adjacent-odd-averaging-cosets} turn the matrix average into
\(q^{4a-2\ell-2}\) times this normalized \(K\)-root average.
The scalar twist contributes
\(\xi(\det(\boldsymbol\Pi^{-1}\diag({\varkappa},1)))
=\xi({\varkappa})\xi(N_\varpi)^{-1}\), so its \({\varkappa}\)-factor cancels the
\(\xi({\varkappa})^{-1}\) in \(\eta({\varkappa})\).

We verify the rank-two projection independently of the quartic
support, also for the average modulo \(T^{\ell+1}\) at even \(m\).
Put \(u_0=\beta_0+V\). Since
\(\varpi_E=T^j u_0(p_X+T^m u_0)\), the coefficient of \(\varpi_E\)
in \(\beta_0\) is
\[
 T^{-j}(p_X+T^m\Tr_{E/K}u_0)^{-1}
 \equiv T^{-j}p_X^{-1}\pmod{T^{m-r_0}\OO_K}.
\]
Here \(v_K(\Tr u_0)\ge1-j\), also in the inseparable case.
Thus the compact vector already has the required root character
on \(n(T^\ell\OO_K)\), since \(\ell\ge j\).
Both finite averages realize the probability integral over
\(T\OO_K\). In the Kirillov model that integral cuts \(y\) to
\(U_K^j\) by orthogonality. There the minimal diagonal parameter
has valuation at least \(1-j\), so the projected function is
\(1_{U_K^j}\). Also \(\zeta|_{U_K^j}=1\) since \(2h<r_0\).

Put
\[
 M=\sum_{{\varkappa}\in U_K^1/U_K^\ell}
   \zeta({\varkappa})(\mathcal P_\ell W_{\min})
      (\boldsymbol\Pi^{-1}\diag({\varkappa},1)).
\]
The exact Bruhat identity is
\[
 \boldsymbol\Pi^{-1}\diag({\varkappa},1)
 =n(P_\varpi)w_2\diag({\varkappa}/N_\varpi,1).
\]
The variable \({\varkappa}/N_\varpi\) has valuation \(-1\);
the inverse variable in the contragredient Kirillov function has
valuation \(1\).
The rank-two functional equation isolates precisely this shell, since
\(2j-r_0=1\).
For a unit \(\varkappa\) on this shell, nonzero compact support
in any summand requires
\[
 \boldsymbol\Pi^{-1}\diag(\varkappa,1)n(z)
 \in N_2(K)\boldsymbol\Pi^{-1} M_{\OO_E^\times}
                              (1+\frP_K^j),\qquad z\in T\OO_K .
\]
If the field unit has residue \(d\), the lower-left entry
multiplied by \(N_\varpi\) has residue \(d\), and the determinant
multiplied by \(N_\varpi\) has residue \(d^2\). Both equal
\(\bar\varkappa\), forcing \(\bar\varkappa=1\).
The projected coefficient is constant on the indicated
\(U_K^\ell\)-cosets, since their diagonal matrices act trivially
on the compact vector and preserve the root average.
The original integral is \(\vol(U_K^j)\), and each
retained unit coset has measure \(\vol(U_K^\ell)\).
Thus
\begin{equation}
 M=\psi_{\mathrm{adj}}(P_\varpi)\zeta(N_\varpi)
 \eps_K(1/2,\Pi_0\otimes\zeta,\psi_{\mathrm{adj}})\,Q^{\ell-j}.
 \label{eq:adjacent-odd-mellin-integral}
\end{equation}
Both standard Euler factors over $K$ are one.

Apply Lemma~\ref{lem:quadratic-low-scalar-gj} over \(K\)
and scale the additive character by \(T^{-j}p_X^{-1}\).
With \(e_0=T^jp_Xu_0\) we get
\[
 \eps_K(1/2,\Pi_0\otimes\zeta,\psi_{\mathrm{adj}})
 =\lambda_0(e_0)^{-1}\zeta(N_{E/K}e_0)^{-1}
   \psi_{\mathrm{adj}}(\Tr_{E/K}e_0).
\]
Here \(e_0\) is a uniformizer since \(2j-r_0=1\).
Moreover
\[
 \varpi_E=e_0(1+T^mu_0/p_X).
\]
The relative unit has \(E\)-depth \(s\).
Its \(\lambda_0\)-value is one because \(s-r_0>0\), and its norm is
invisible to \(\zeta\).
Finally
\[
 \psi_{\mathrm{adj}}(\Tr(\varpi_E-e_0))
 =\psi_K\!\left(T^mp_X^{-1}(\Tr u_0)^2\right)=1,
\]
since its valuation is at least \(m-r_0+1>0\).
Therefore the epsilon-factor expression in \eqref{eq:adjacent-odd-mellin-integral}
is exactly \(\lambda_0(\varpi_E)^{-1}\).

The common Rankin--Selberg reduction has determinant factor \(q^s\),
central factor \(\omega_\tau(T)^{-s}\), and one original quotient
volume for each retained coset; that quotient volume cancels.
Combining the projection, the negative Fourier coefficient,
and \eqref{eq:adjacent-odd-mellin-integral}, all \(q\)-powers cancel:
\[
 s+(4a-2\ell-2)-1+2(\ell-j)=0.
\]
The remaining scalar is
\[
 -\omega_\tau(T)^{-s}\eta(T^s/B_\Phi)\,
   \omega_4(T)^{-D}\xi(N_\varpi)^{-1}
   \lambda_0(\varpi_E)^{-1}.
\]
The central character gives
\(\omega_4(T)^{-D}\xi(N_\varpi)^{-1}
 \lambda_0(\varpi_E)^{-1}=\xi_E(\rho)^{-1}\).
Since \(s\) is odd and \(\omega_\tau(T)=-\eta(T)\),
\[
 \omega_\tau(T)^{-s}\eta(T^s/B_\Phi)=-\eta(B_\Phi)^{-1}.
\]
This cancels the fixed negative Fourier sign and proves
\eqref{eq:adjacent-odd-final-factor}.
Since \(2h<r_0\), this is \(\Delta_W\) by
\S\ref{subsec:rev-found-regular-trace}, which also gives the
spectral and additive normalizations. Apply
Lemma~\ref{rev-all-normalizations} to the duals.
\end{proof}

\begin{proposition}[Even scalar conductor below the minimal break]
\label{prop:even-order-two-adjacent}
Use the matching data and coefficients of
\S\ref{subsec:rev-found-regular-trace}, now with
\[
  2h<r_0<m,\qquad m=2\ell.
\]
The canonical quartic candidate and
matching quadratic test satisfy the local-factor comparison, with
central Rankin--Selberg factor
\begin{equation}
 \Delta_A=\xi_E(\rho)^{-1}\eta(B_\Phi)^{-1}.
 \label{eq:adjacent-even-final-factor}
\end{equation}
\end{proposition}

\begin{proof}
Retain the companion parameters in
\eqref{eq:adjacent-odd-parameters} and put
\begin{equation*}
 j=(r_0+1)/2\leq\ell,\qquad D=m-j,\qquad s=2D+1,
 \qquad a=\ell-D,\qquad b=\ell+1.
\end{equation*}
The minimal representation still has odd Swan conductor, so it
has no independent middle refinement.
We use the projected vector of
Lemma~\ref{lem:integral-period-two-companion-vector}. Its upper-root
average has domain \(T^aM_2(\OO_F)/T^{\ell+1}M_2(\OO_F)\)
and probability weight \(q^{-4(D+1)}\), including \(a\le0\).

Write the quadratic double-coset representatives as
\begin{equation}
 j_{\mathrm{test}}=M_{(T^s/B_\Phi){\varkappa}}(1+T^\ell H),
 \qquad {\varkappa}\in U_K^1/U_K^\ell.
 \label{eq:adjacent-even-test-representatives}
\end{equation}
The middle variable \(H\) runs through a three-dimensional quotient
of \(M_2(k)\).  Its one-dimensional denominator is the conjugate of the generic upper-root line by
\(M_{\overline{T^s/B_\Phi}}\); it need not be the original upper-root line.
The complete paired coefficient is invariant on this denominator.

The support argument in Proposition~\ref{prop:odd-order-two-adjacent}
still forces \(Z\in T M_2\) and \(\bar {\varkappa}=1\).
The middle factor in \eqref{eq:adjacent-even-test-representatives}
does not change these residue conclusions.
Its conjugation past \(n_+(Z)\) produces an upper-cross increment of
depth \(\ell+1\).
The minimal lower coefficient has pole at most \(j\le\ell\), so its
ordinary trace is trivial; the dominant \(K\)-scalar has zero trace
against this cross increment.
Hence this factor can be separated with its exact middle action.

The diagonal field-linearity argument now works modulo \(T^\ell\),
and the upper block of \(\frP^m\) has depth \(\ell+1\).
It forces \(Z\) to be \(K\)-linear modulo \(T^{\ell+1}\).
Consequently the original matrix average is exactly
\begin{equation*}
 q^{4a-2\ell-4}
 \left(
 Q^{-\ell}\sum_{z\in T\OO_K/T^{\ell+1}\OO_K}
       \psi_{\mathrm{adj}}(-z)\Pi_0(n(z))
 \right),
\end{equation*}
times the upper matrix coefficient.
The coset comparison \eqref{eq:adjacent-odd-averaging-cosets} and the
ordinary basis-correction calculation in
Proposition~\ref{prop:odd-order-two-adjacent} apply unchanged.
The root projector has Kirillov function \(1_{U_K^j}\).
It is invariant under the last unit digit \(U_K^\ell\), which
has already been assigned to the middle variable in
\eqref{eq:adjacent-even-test-representatives}.

For the middle variable and its normalization, the upper algebra is the tensor product of two \(q\)-dimensional
Heisenberg planes.
On the first plane its ordinary central character is reciprocal to
that of the quadratic test.
Its radical refinement is reciprocal as well: \(\zeta\) is
trivial on \(U_K^\ell\), and the minimal diagonal trace at depth \(\ell\)
has valuation at least \(\ell-j+1>0\).
Thus the test realizes the contragredient of the representation on this plane.
The trace-corrected conjugation identity identifies the residue actions;
their determinant-one implementations agree, by uniqueness
on the odd residue torus.

Choose \(a_0\in k_2^\times\) with
\(a_0^2=\overline{B_\Phi/T^s}=\overline{N_\varpi/T}\), and let \(\mathsf S_0\)
be its prescribed determinant-one plane operator at \(a_0^{-1}\).
We distinguish two identifications of the planes. In the split
basis for \(\varpi_E\), both normalized upper-root lines coincide.
Indeed the flag change is in \(1+\frP^s\), so it has no effect
in grade \(m\). The ordinary trace is divided out on each
upper root and both radical characters come from the same
determinant character after the minimal trace is removed.
Write \(A(u)\) for the normalized torus operator of the residue
unit \(u\), so \(\mathsf S_0=A(a_0)^{-1}\). In these coordinates
conjugation by \(\varpi_E\) interchanges the two diagonal
increments, conjugating the one moved to the first block by
\(a_0^2\). Thus the operator, up to scalar, is
\((A(a_0^2)\otimes I)\operatorname{Flip}\).
Transporting the second plane by \(A(a_0)\) gives the symmetric
identification of Proposition~\ref{prop:rev-found-normalizer-sign}.
In that identification the inverse normalizer and test-unit operators are
\begin{equation*}
 \mathsf W_E(\varpi_E^{-1})
   =-(\mathsf S_0\otimes \mathsf S_0)\operatorname{Flip},
 \qquad
 \mathsf W_{\mathrm{test}}(T^s/B_\Phi)
   =\eta(T^s/B_\Phi)\,\overline{\mathsf S_0^2}.
\end{equation*}
Proposition~\ref{prop:rev-found-normalizer-sign} gives the negative sign.
As in the odd case \eqref{eq:adjacent-odd-normalizer}, the minimal
product traces vanish on the normalized upper quotient for every
\(r_0<2m\), and its linear character is retained separately.

Let \(v_{\xi,1},v_{\xi,2}\) be its two normalized generic vectors and set
\(c_W=v_{\xi,1}^*\mathsf S_0v_{\xi,2}\).
The second generic line is now the image of the first under
\(A(a_0)\), so \(|c_W|=1\) independently of the phases of the
chosen unit vectors.
For a normalized Weyl operator \(\mathsf D_1(H)\) on the first plane, the paired
coefficient, after the scalar labels and ordinary phases have
been extracted, is
\[
 -(v_{\xi,1}^*\mathsf S_0v_{\xi,2})(v_{\xi,2}^*\mathsf S_0\mathsf D_1(H)v_{\xi,1})\,
       \overline{v_{\xi,1}^*\mathsf S_0^2\mathsf D_1(H)v_{\xi,1}}.
\]
There are \(q^2\) radical classes; their reciprocal characters
cancel.  Passing from the \(M_2(k)\)-sum to the generic
quotient divides by \(q\).
The Weyl orthogonality identity
\[
 \sum_{\bar H\in M_2(k)/k_2}
 (v_{\xi,2}^*\mathsf S_0\mathsf D_1(\bar H)v_{\xi,1})\,
 \overline{v_{\xi,1}^*\mathsf S_0^2\mathsf D_1(\bar H)v_{\xi,1}}
 =q\,v_{\xi,2}^*\mathsf S_0^{-1}v_{\xi,1}
\]
therefore gives the exact \emph{unnormalized} middle sum
\begin{equation}
 -q^2|c_W|^2.
 \label{eq:period-two-middle-schur-sum}
\end{equation}
By the equality of the normalized lines this is \(-q^2\).

Equation~\eqref{eq:adjacent-odd-mellin-integral} and its
Godement--Jacquet evaluation give the rank-two period:
\begin{equation*}
 \begin{aligned}
 \sum_{{\varkappa}\in U_K^1/U_K^\ell}\zeta({\varkappa})
 W_{\min,\mathcal P}(\boldsymbol\Pi^{-1}\diag({\varkappa},1))
 &={}
 \psi_{\mathrm{adj}}(P_\varpi)\zeta(N_\varpi)
 \,Q^{\ell-j}\\
 &\quad\cdot\eps_K(1/2,\Pi_0\otimes\zeta,\psi_{\mathrm{adj}})\\
 &={}\lambda_0(\varpi_E)^{-1}Q^{\ell-j}.
 \end{aligned}
\end{equation*}
The second equality follows from the single-coset evaluation in the
proof of Proposition~\ref{prop:odd-order-two-adjacent}; its trace
error has valuation at least \(m-r_0+1>0\).

The Rankin--Selberg reduction contributes \(q^{s+1}\), where the extra \(q\)
is its column volume.  All powers cancel exactly:
\[
 (s+1)+(4a-2\ell-4)+2+2(\ell-j)=0.
\]
The middle minus sign cancels the minus sign in
\(\omega_\tau(T)^{-s}\eta(T^s/B_\Phi)=-\eta(B_\Phi)^{-1}\).
This proves \eqref{eq:adjacent-even-final-factor}.
The right side is \(\Delta_W\) since \(2h<r_0\).
The common conductor and determinant in
\S\ref{subsec:rev-found-regular-trace} give the comparison for
all spectral parameters and additive characters.
\end{proof}

\subsubsection{Projection by principal-unit averaging}

\begin{lemma}[Averaging over the last principal-unit quotient]
\label{lem:even-period-two-last-unit}
We use the coordinates of Definition~\ref{def:period-two-coordinates}
with \(m=2\ell\) and \(m-j\ge1\). Let \(\xi,\zeta\) be quasi-characters of \(K^\times\), and let the test have inducing
character \(\eta=\xi^{-1}\zeta\), where
\(j\le h=\Sw(\zeta)<m\), and ordinary coefficient
\(X=t+T^{m-h}v\).
Pairing the last principal-unit quotient of the test with the
averaged pointed Whittaker vector projects the upper-block average
to the matrices whose leading residue annihilates \(1\in k_2\).
The result is a probability average on this projected quotient;
the right middle operator disappears with its full refinement retained.
If an independent support calculation also forces the leading block
to be \(K\)-linear, the projection forces that block to vanish.
Its coefficient relative to the probability average on the next
upper-block quotient is then exactly \(q^{-2}\).
\end{lemma}

\begin{proof}
Put \(D=m-j\), \(a=\ell-D\), \(b=\ell+1\),
\(Q=q^2\), and \(p_t=t+t^\sigma\).
For $x\in k_2$, choose a lift and put $u_x=1+T^\ell x$.
Let $\mathcal E_x$ be the matrix of multiplication by $u_x$
in the first test block.
For $R_0\in M_2(k)$, write $R_0(1)\in k_2$ for its first
column in the basis $(1,t)$.
Let
\[
 v_{\mathrm{av}}=q^{-4(b-a)}
 \sum_{R\in T^aM_2(\OO_F)/T^bM_2(\OO_F)}
       \psi_N(n_R)^{-1}\pi(n_R)v_{\mathrm{type}} .
\]
For any linear functional $\mathcal L$ on the representation space,
the paired last-unit sum is
\begin{equation}
 \begin{split}
 &\sum_{x\in k_2}\eta(u_x)\mathcal L\bigl(\pi(\mathcal E_x)v_{\mathrm{av}}\bigr)\\
 &\quad=Qq^{-4(b-a)}
 \sum_{\substack{R\in T^aM_2/T^bM_2\\
                 \overline{T^{-a}R}(1)=0}}
       \psi_N(n_R)^{-1}\mathcal L\bigl(\pi(n_R)v_{\mathrm{type}}\bigr)\\
 &\quad=Qq^{-4(b-a)}
 \sum_{\substack{\widetilde R\in T^aM_2/T^bM_2\\
                 R_0(1)=0}}
       \psi_F(T^{-j}\tr_F\widetilde R)^{-1}
       \mathcal L\bigl(\pi(n_+(\widetilde R))v_{\mathrm{type}}\bigr).
 \end{split}
 \label{eq:even-period-two-last-unit}
\end{equation}
Here $R_0=\overline{T^{-a}\widetilde R}$.  The last expression is
a probability average on a set of cardinality $q^{4(b-a)-2}$.
In particular the right middle operator has disappeared by
its action on the pointed vector, with its refinement
retained throughout the calculation.

If an independently established support calculation additionally
forces the leading $R_0$ to be $K$-linear, the projection in \eqref{eq:even-period-two-last-unit}
forces $R_0=0$.  In that case its coefficient relative to the
probability average on $T^{a+1}M_2/T^bM_2$ is exactly
$Qq^{-4}=q^{-2}$.

In the basis $(1,t)$,
\[
 [M_t^{(t)},N_{12}]=I+p_tN_{12},\qquad p_tN_{12}=I+\sigma.
\]
Consequently
\begin{equation*}
 \tr_{k}(p_tN_{12}M_x^{(t)}R_0)
 =\Tr_{k_2/k}(xR_0(1)).
\end{equation*}
The change from the companion basis to the type basis has the form
\[
 C_{\tr}=L_D\begin{pmatrix}I&U_0\\0&S\end{pmatrix},
 \qquad Z_0=U_0S^{-1},\qquad v(Z_0)=-(h-j).
\]
Write $h_x=M_{u_x}$ for multiplication in the test basis $(1,X)$.
Then $\mathcal E_x=C_{\tr}\diag(h_x,I)C_{\tr}^{-1}$.
Since the defining companion block is $X$, the coefficient
$\beta$ satisfies the exact trace identity
\begin{equation}
 \tr_F(\beta(\mathcal E_x-I))
 =T^{-m}\tr_F(M_X(h_x-I)).
 \label{eq:even-test-ordinary-trace}
\end{equation}
Set $A_x=(I-h_x)Z_0$ and
\[
 K_x=L_D\diag(h_x,I)L_D^{-1}
     =\begin{pmatrix}h_x&0\\B_0(h_x-I)&I\end{pmatrix}.
\]
Direct multiplication gives the ordered identities
\begin{equation}
 \mathcal E_x=n_{A_x}K_x,\qquad
 \mathcal E_xn_R=n_{R'}K_x,\qquad R'=h_xR+A_x .
 \label{eq:even-whittaker-affine-reindexing}
\end{equation}
The affine map preserves the full averaging quotient and its probability
measure.  Indeed $v(A_x)=\ell-(h-j)=a+(m-h)>a$, while
$h_x-I$ has depth $\ell$; it also fixes $R_0$.

The element $K_x$ lies in the middle group.  Its residue
class is $\diag(M_x^{(t)},0)$, a radical class in the first
quadratic plane.  The canonical full-character normalization therefore
gives on the pointed type vector
\[
 \pi(K_x)v_{\mathrm{type}}=
 \psi_F\bigl(\tr_F(\beta(K_x-I))\bigr)R_\xi(x)v_{\mathrm{type}}.
\]
This formula includes the complete ordinary minimal trace, whether or
not that trace is trivial.  Since $\zeta$ is ordinary on $U_K^\ell$,
the test has the exact inverse refinement
\[
 \eta(u_x)=
 \psi_F\bigl(-T^{-m}\tr_F(M_X(h_x-I))\bigr)
 R_\xi(x)^{-1}.
\]
Moreover $(n_{A_x}-I)(K_x-I)=0$ exactly.  Consequently
\eqref{eq:even-test-ordinary-trace} shows that the affine
averaging constant, the ordinary factor of $K_x$, and the test
ordinary factor cancel, as do their reciprocal refinements.

After the change of variable \eqref{eq:even-whittaker-affine-reindexing},
the only remaining factor is
$\psi_N(n_{(h_x-I)R})$.
To compute it, use the linear averaging character
$\psi_N(n_Z)=\psi_F(\tr_F(\beta(n_Z-I)))$.
The visible terms are
\[
 \begin{aligned}
 \tr_F\bigl(\beta(n_Z-I)\bigr)
 &=T^{-j}\tr_F\bigl((I+[M_t^{(t)},N_{12}])Z\bigr)\\
 &\quad+T^{D-j}\tr_F(M_{r_{\varpi}}^{(t)}N_{12}Z)\\
 &\quad+T^{2D-j}\tr_F(M_{n_{\varpi}}^{(t)}N_{12}ZN_{12}).
 \end{aligned}
\]
For $Z=(h_x-I)R$ its depth is at least $\ell+a=j$.
The last two terms have positive valuation.  Thus the remaining
factor is exactly
\[
 \Psi\bigl(\tr(p_tN_{12} M_x^{(t)}R_0)\bigr)
 =\Psi_K\bigl(xR_0(1)\bigr).
\]
The absolute trace pairing on $k_2$ is perfect, so summing over
$x$ gives $Q\,\mathbf1_{\{R_0(1)=0\}}$.

The fractional change of variable preserves $R_0$.  On the retained
set there is a unique $z\in k_2$ such that $R_0=M_z^{(t)}N_{12}$.  Therefore
\[
 R_0N_{12}=0,\qquad N_{12}R_0=\frac{\Tr_{k_2/k}(z)}{p_t}\,N_{12},
 \qquad \omega_{\mathrm{frac}}(R_0)=1.
\]
The matrix $N_{12}R_0$ lies in the second generic upper-root line.  Its complete normalized middle operator fixes
$v_{\mathrm{type}}$; this uses the ordinary division in
\eqref{eq:period-two-even-whittaker-coefficient}, not a replacement of
the quadratic refinement by its polarization.  Applying that
formula proves the final equality in
\eqref{eq:even-period-two-last-unit}.  The first-column condition
has codimension two over $k$, proving the count.
\end{proof}

\begin{corollary}[Equivariance of the averaged vector]
\label{cor:even-period-two-averaged-vector-equivariance}
Let $V_\xi$ be the first quadratic middle space and $v_2$ the
pointed vector in the second space.  Include the fixed minimal pointed
vector in the following notation, and put
\[
 \mathcal S(w)=q^{-4(b-a)+2}
 \sum_{\substack{\widetilde R\in T^aM_2/T^bM_2\\R_0(1)=0}}
 \psi_F(T^{-j}\tr_F\widetilde R)^{-1}
 \pi(n_+(\widetilde R))(w\otimes v_2).
\]
For $H\in M_2(k)$, let $h_H$ be the test lift of
$I+T^\ell H$, let $\mathcal E_H$ be the corresponding matrix,
and write $\mathsf D_1(H)$ for its complete normalized first-plane operator.
Then
\begin{equation*}
 \pi(\mathcal E_H)\mathcal S(w)=
 \psi_F\bigl(\tr_F(\beta(\mathcal E_H-I))\bigr)
 \mathcal S(\mathsf D_1(H)w).
\end{equation*}
This is an identity of vectors for every $w\in V_\xi$.
\end{corollary}

\begin{proof}
The affine reindexing in \eqref{eq:even-whittaker-affine-reindexing} fixes $R_0$ and the restricted averaging
domain.  Its variable factor is
$\Psi(\tr(p_tN_{12}HR_0))=1$, since $R_0p_tN_{12}=0$.
The right middle factor is $I\otimes\mathsf D_2(\alpha_RN_{12})$; it
commutes with every first-plane operator and fixes $v_2$,
where $\alpha_R=\Tr_{k_2/k}(z)/p_t$ when
$R_0=M_z^{(t)}N_{12}$.
The constant factor is
\eqref{eq:even-test-ordinary-trace}.  These exact statements
prove the asserted equivariance of $\mathcal S$.
\end{proof}

\begin{lemma}[Weyl orthogonality after unit averaging]
\label{lem:period-two-retained-weyl-sum}
We use the intertwiner $\mathcal S$ of
Corollary~\ref{cor:even-period-two-averaged-vector-equivariance}.
Let $v_\xi$ be the common unit pointed vector under the duality,
and let $\mathsf S_{\mathrm{test}}$ be the unitary residue operator
in the test coefficient
$\overline{\langle v_\xi,\mathsf S_{\mathrm{test}}\mathsf D_1(H)v_\xi\rangle}$.
For every linear functional $\mathcal L_{\mathrm{mid}}$ on the
image of $\mathcal S$,
\begin{equation*}
 \frac1q\sum_{\bar H}
 \mathcal L_{\mathrm{mid}}\bigl(\mathcal S(\mathsf D_1(\bar H)v_\xi)\bigr)
 \overline{\langle v_\xi,\mathsf S_{\mathrm{test}}\mathsf D_1(\bar H)v_\xi\rangle}
 =\mathcal L_{\mathrm{mid}}\bigl(\mathcal S(\mathsf S_{\mathrm{test}}^{-1}v_\xi)\bigr),
\end{equation*}
where $\bar H$ runs over the $q^2$ nondegenerate middle classes.
\end{lemma}

\begin{proof}
After the radical sum in Lemma~\ref{lem:even-period-two-last-unit},
the remaining generic quotient is $q^{-1}$ times the nondegenerate
Weyl sum.  Operator orthogonality gives
\[
 \sum_{\bar H}\mathsf D_1(\bar H)
 \overline{\langle v_\xi,\mathsf S_{\mathrm{test}}\mathsf D_1(\bar H)v_\xi\rangle}
 =q\mathsf S_{\mathrm{test}}^{-1}v_\xi v_\xi^*.
\]
Applying this identity to $v_\xi$, followed by
$\mathcal L_{\mathrm{mid}}\circ\mathcal S$, gives the asserted weighted sum.
The unnormalized radical sum has already changed the normalization
in $\mathcal S$, so no further power of $q$ occurs.
\end{proof}

\begin{definition}[The retained principal-unit average]
\label{def:period-two-unit-average}
We use the period-two coordinates with
$m=2\ell-1+\kappa$, $\kappa\in\{0,1\}$, and $r_0=2j-1$.
Let $\zeta$ be a quasi-character of $K^\times$ with Swan conductor
$j\leq h<m$ and ordinary coefficient $T^{-h}v$, where
$v\in\OO_K^\times$.  Put $\ell_\zeta=\lceil h/2\rceil$ and
\[
 Q=q^2,\qquad c_0=h-j,\qquad\psi_0(x)=\psi_K(T^{-j}x),
 \qquad e_L=v+T^{c_0}\varpi,\qquad\beta_v=T^{-c_0}v.
\]
Write $\rho_{\min}(g)$ for the local operator inherited from the
quartic representation after the scalar twist has been removed, and let $v_{\min}$
be its normalized pointed vector and $\lambda_0$ its field
quasi-character.  Identify $E$ with its multiplication algebra in
the $K$-basis $(1,\varpi)$, and define
\[
 n(R)=\begin{pmatrix}1&R\\0&1\end{pmatrix},\qquad
 \iota({\varkappa})=n(\beta_v)\diag({\varkappa},1)n(\beta_v),\qquad
 \mathcal N_R=\psi_0(-R)\rho_{\min}(n(R)).
\]
The retained principal-unit matrix product is $e_L^{-1}\iota({\varkappa})$,
with weight $\zeta({\varkappa})$.
For the $K$-root cutoffs
\[
 a_K=j-\ell+1,\qquad b_K=\ell,\qquad a_K+b_K=j+1,
\]
and, for each $u\leq b_K$ used below, put
\[
 S_{u,b_K}=Q^{-(b_K-u)}
 \sum_{R\in T^u\OO_K/T^{b_K}\OO_K}\mathcal N_R v_{\min}.
\]
The original unit domain is
\[
 \mathcal U=
 \begin{cases}
  \OO_K^\times,&i_0=0,\\
  U_K^{i_0},&i_0>0,
 \end{cases}
 \qquad i_0=\max(0,\ell-2(m-h)).
\]
Let $\mathcal L$ be the fixed contracted quartic functional after
the root and middle averages, normalized by
$\mathcal L(v_{\min})=1$ and satisfying the local $K$-root identity
of Corollary~\ref{cor:period-two-local-k-root-row}.
Here the finite residue action is kept separately from the
scalar calculation. To specify the normalization, let
\(\pi\) act in the split coordinates and put
\[
 U(z)=\xi_E([z])^{-1}\pi([z]I_2),\qquad
 z\in k_2^\times,\qquad \xi_E=\lambda_0(\xi\circ N_{E/K}),
\]
where brackets denote constant lifts in \(K\).
This is a representation commuting with \(\pi(\GL_2(K))\).
For \(d=T^i u\in K^\times\), \(u\) a unit, put
\(z(d)=\bar u^{1/2}\). In the retained calculation take
\[
 \rho_{\min}(g)=\xi(\det_K g)^{-1}
 U(z(\det_K g))^{-1}\pi(g).
\]
Both corrections are multiplicative. Use the pointed type
vector before the fractional average. The functional can be
taken to be the normalized quartic functional on this vector
and its translates. In the local root identity the determinants
are equal, and \(U\) preserves the ordinary character space
since the constant multipliers commute with \(\beta\).
Thus the identity applies also with these corrections.
No Whittaker model over \(K\) is required.
\end{definition}

\begin{lemma}[Averaging over deep principal units]
\label{lem:deep-unit-average}

Put
\[
 n=\lfloor h/2\rfloor,\qquad d_0=n+1,\qquad d_{\mathrm{root}}=j-n.
\]
Then the exact vector identity is
\begin{equation*}
 \sum_{\nu\in U_K^{d_0}/U_K^{b_K}}
      \zeta(\nu)\rho_{\min}(\iota(\nu))S_{a_K,b_K}=S_{d_{\mathrm{root}},b_K}.
\end{equation*}
Consequently the original unit sum, with its original root
probability, reduces to
\begin{equation}
 \sum_{{\varkappa}\in\mathcal U/U_K^{d_0}}
 \zeta({\varkappa})\,\mathcal L\bigl(\rho_{\min}(e_L^{-1}\iota({\varkappa}))S_{d_{\mathrm{root}},b_K}\bigr).
 \label{eq:period-two-core-reduced-unit-sum}
\end{equation}
There is no omitted power of $Q$.
\end{lemma}

\begin{proof}
By the type groups in the proof of
Lemma~\ref{lem:integral-period-two-companion-vector},
\(U_E^1(1+\frP_K^j)\) acts on the whole type space through
the interior character. Its determinant twist is removed in
\(\rho_{\min}\), and its residue determinant is one.
In particular \(n(T^\ell\OO_K)\) has grade at least
\(2\ell-1\ge j\) and acts by \(\psi_0\), so the vector
sums are independent of the lifts.
The inverse-unit convention follows from the exact identity
\begin{equation*}
 \widehat R=R+\beta_v({\varkappa}^{-1}-1),\qquad
 e_L^{-1}\iota({\varkappa})n(R)
 =e_L^{-1}\diag({\varkappa},1)n(\widehat R).
\end{equation*}
For $\nu\in U_K^{d_0}$, the normalized minimal type action of
$\diag(\nu,1)$ fixes $v_{\min}$.
Indeed it belongs to the ordinary minimal type subgroup, and its ordinary
trace against
$\left(\begin{smallmatrix}0&n_{\varpi}\\1&r_{\varpi}\end{smallmatrix}\right)$
is zero.  Direct multiplication therefore gives
\[
 \rho_{\min}(\iota(\nu))\rho_{\min}(n(R))v_{\min}
 =\rho_{\min}\bigl(n(\nu R+\beta_v(1-\nu))\bigr)v_{\min} .
\]
This affine map preserves the full averaging quotient: its shift
has depth $d_0-c_0\geq a_K$, and $\nu$ is a unit.
Set $y=1-\nu^{-1}$.  After reindexing the whole root quotient, its
variable factor is $\psi_0(yR)$.
The product of its constant factor with $\zeta(\nu)$ is
\[
 \psi_K\bigl(T^{-h}v(\nu+\nu^{-1})\bigr)=1,
\]
because $v(\nu+\nu^{-1})\geq2d_0$ and $2d_0-h>0$.
Thus the displayed phase retains the inverse-unit correction before the next step proves it trivial.

The map $\nu\mapsto y$ is a bijection from
$U_K^{d_0}/U_K^{b_K}$ onto $T^{d_0}\OO_K/T^{b_K}\OO_K$.
Its additive annihilator under $\psi_0(yR)$ is precisely
$R\in T^{d_{\mathrm{root}}}\OO_K/T^{b_K}\OO_K$.
The unnormalized unit sum contributes $Q^{b_K-d_0}$ and the restriction
of the averaging probability contributes $Q^{a_K-d_{\mathrm{root}}}$.
Their product is
\[
 Q^{a_K+b_K-d_0-d_{\mathrm{root}}}=Q^{a_K+b_K-j-1}=1,
\]
which proves that the deep-unit average is exactly
$S_{d_{\mathrm{root}},b_K}$.
Finally $\iota({\varkappa}\nu)=\iota({\varkappa})\iota(\nu)$, and
$d_0\geq i_0$, so the decomposition of the original unit domain
into these deep cosets is valid.  This proves
\eqref{eq:period-two-core-reduced-unit-sum}.
\end{proof}

\begin{lemma}[The minimal field action on a root translate]
\label{lem:root-translate-field-action}

We use Definition~\ref{def:period-two-unit-average} and put
$d_{\mathrm{root}}=j-\lfloor h/2\rfloor$.
For $v(R)\geq d_{\mathrm{root}}$, the field quasi-character
$\lambda_0$ gives
\begin{equation}
 \begin{gathered}
 \rho_{\min}(e_L^{-1})\mathcal N_R v_{\min}
 =\lambda_0(e_L)^{-1}\chi_h(R)\mathcal N_R v_{\min},\\
 \chi_h(R)=
 \begin{cases}
  1,&h=2\ell_\zeta-1,\\
  \Psi_K(\bar v z^2),&h=2\ell_\zeta,\quad R=T^{j-\ell_\zeta}vz.
 \end{cases}
 \end{gathered}
 \label{eq:period-two-core-field-word}
\end{equation}
In the even case only the residue of $z$ matters.
\end{lemma}

\begin{proof}
For any \(e\in\OO_E^\times\) the reduction of its norm is
\(\bar e^2\), also for an inseparable type field.
Writing \(e=[\bar e]e_1\) with \(e_1\in U_E^1\) therefore gives
\(\rho_{\min}(e)=\lambda_0(e)I\) on the type space.
This uses the removal of \(U(\bar e)\), without requiring
the original pointed vector to be a residue eigenvector.
Set $w=v+T^{c_0}r_{\varpi}$ and $N_e=N(e_L)$.  For
$C_R=n(R)^{-1}e_L^{-1}n(R)e_L$, direct
multiplication gives
\begin{equation*}
 \tr_K\left(
 \begin{pmatrix}0&n_{\varpi}\\1&r_{\varpi}\end{pmatrix}(C_R-I)\right)
   =N_e^{-1}R^2T^{c_0}w.
\end{equation*}
The linear terms cancel by the exact identity
$n_{\varpi}T^{2c_0}+w^2+N_e+r_{\varpi}T^{c_0}w=0$.
For $v(R)\geq d_{\mathrm{root}}$, $C_R$ lies in the ordinary minimal type subgroup.
Indeed its diagonal increments have depth at least
$\lceil h/2\rceil$, its lower increment has depth at least
$\lceil h/2\rceil+c_0$, and its upper increment has depth at least
$\min(\lceil h/2\rceil+1,j+(h\bmod2))$.
These are the required bounds for the opposite-order subgroup
$1+\frP_K^j$, since $j\leq h$.

The commutator trace, after division by $T^j$, has valuation at least $1$ for odd $h$ and at least $0$
for even $h$.  In the even case only the critical residue contributes.
Thus the phase in \eqref{eq:period-two-core-field-word} is the ordinary-character value.  Applying the retained type
action to the commutator gives
\eqref{eq:period-two-core-field-word}.
\end{proof}

\begin{proposition}[Evaluation of the principal-unit average]
\label{prop:period-two-core-unit-contraction}
The normalized unit sum of Lemma~\ref{lem:deep-unit-average}, equation~\eqref{eq:period-two-core-reduced-unit-sum},
is
\begin{equation*}
 \lambda_0(e_L)^{-1}
 \begin{cases}
  1,&h\ \text{odd},\\
  \mathcal Q_\zeta(\tau_v),&h=2\ell_\zeta,
 \end{cases}
\end{equation*}
where
\[
 \mathcal Q_\zeta(x)=
  \zeta(1+T^{\ell_\zeta}x)^{-1}\psi_K(T^{-\ell_\zeta}vx),\qquad
 b_v(x,z)=\Psi_K(\bar v xz),
\]
and $\tau_v$ is the unique characteristic element satisfying
$b_v(\tau_v,z)=b_v(z,z)$ for every $z\in k_2$.
No preliminary assumption on ${\varkappa}$ beyond the original column
restriction is needed.
\end{proposition}

\begin{proof}
An exact $2$ by $2$ identity gives
\[
 e_L^{-1}\iota({\varkappa})e_L
 =n(q_{\varkappa})\diag(1,{\varkappa}),\qquad
 q_{\varkappa}=(1-{\varkappa}^{-1})(\beta_v+r_{\varpi}).
\]
Retain the fixed coefficient
\[
 W_{\mathcal L}({\varkappa})=\mathcal L\bigl(
       \rho_{\min}(n(q_{\varkappa})\diag(1,{\varkappa}))v_{\min}\bigr)
\]
without evaluating it.  Corollary~\ref{cor:period-two-local-k-root-row}
and Lemma~\ref{lem:root-translate-field-action} give, for $R\in T^{d_{\mathrm{root}}}$,
\begin{equation*}
 \mathcal L\bigl(\rho_{\min}(e_L^{-1}\iota({\varkappa}))\mathcal N_R v_{\min}\bigr)
 =\lambda_0(e_L)^{-1}\chi_h(R)
      \psi_0(({\varkappa}^{-1}-1)R)\,W_{\mathcal L}({\varkappa}).
\end{equation*}
This is the needed relative equivariance identity; it does not evaluate
$W_{\mathcal L}({\varkappa})$ outside the final unit neighborhood.
If the character on the right is not well-defined on the finite
root quotient, the periodicity of the left side forces $W_{\mathcal L}({\varkappa})=0$.
In particular, when $d_{\mathrm{root}}=b_K$, the translations $R\mapsto R+T^{b_K}z$
already force ${\varkappa}-1\in T^{j-b_K+1}\OO_K$; no nontrivial
finite root digit is needed at this endpoint.

Suppose first that $h=2\ell_\zeta-1$.  Then
$d_{\mathrm{root}}=j-\ell_\zeta+1$ and $\chi_h=1$.
Fourier orthogonality in $R$ forces
${\varkappa}-1\in T^{\ell_\zeta}\OO_K$.
There is only the identity coset left in
$\mathcal U/U_K^{d_0}$, since $d_0=\ell_\zeta$.
At that coset $q_{\varkappa}=0$ and $W_{\mathcal L}(1)=1$, proving the odd case.

Now let $h=2\ell_\zeta$.  The digits of $R$ beyond $T^{d_{\mathrm{root}}}$ first force
${\varkappa}-1\in T^{\ell_\zeta}\OO_K$.
This conclusion is automatic from periodicity when the remaining
root quotient has only its critical digit.
Only at this point evaluate $W_{\mathcal L}({\varkappa})$.
The diagonal element belongs to the ordinary minimal type and
has value $\psi_0(r_{\varpi}({\varkappa}-1))$; also $v(q_{\varkappa})\geq d_{\mathrm{root}}\geq a_K$.
The local fractional-root formula therefore gives
\[
 W_{\mathcal L}({\varkappa})=\psi_0(q_{\varkappa}+r_{\varpi}({\varkappa}-1))
     =\psi_K(T^{-h}v(1-{\varkappa}^{-1})).
\]
The discarded $r_{\varpi}$ term is
$r_{\varpi}({\varkappa}+{\varkappa}^{-1})$ and has remaining valuation at least
$1+2\ell_\zeta-j>0$.

Write ${\varkappa}=1+T^{\ell_\zeta}x$.  Keeping the inverse-unit term through its
visible quadratic order gives
\[
 \zeta({\varkappa})W_{\mathcal L}({\varkappa})
  =\mathcal Q_\zeta(x)^{-1}b_v(x,x)
  =\mathcal Q_\zeta(x).
\]
The second equality uses the refinement identity
$\mathcal Q_\zeta(x)^2=b_v(x,x)$.
Also, for $R=T^{j-\ell_\zeta}vz$, the factors $\psi_0(({\varkappa}^{-1}-1)R)$ and $\chi_h(R)$ are
$b_v(x,z)$ and $b_v(z,z)$, respectively.
The deeper root digits have probability one.  The unnormalized critical
unit sum and the critical averaging probability therefore leave
\begin{equation*}
 \frac1Q\sum_{x,z\in k_2}
    \mathcal Q_\zeta(x)b_v(x,z)b_v(z,z)
   =\mathcal Q_\zeta(\tau_v).
\end{equation*}
This is finite additive orthogonality, with its normalization
displayed explicitly.

For example, if
$\Psi_K(u)=(-1)^{\Tr_{k_2/\mathbb F_2}(\alpha_{\Psi} u)}$,
then $\tau_v=(\alpha_{\Psi}\bar v)^{-1/2}$.
Since $k_2/k$ is quadratic, its absolute degree is even, and
$\mathcal Q_\zeta(\tau_v)^2=b_v(\tau_v,\tau_v)=1$.
Its sign remains the prescribed character value;
no refinement has been replaced by its polarization.
Finally $\lceil h/2\rceil\geq i_0$, so the selected unit lies
in the original unit domain.  This evaluates the average
without altering the original column restriction or its measure.
\end{proof}

\subsection{Local factors below and above the minimal break}

\subsubsection{Quadratic tests below the minimal break}

\begin{theorem}[Quadratic twists below the minimal break]
\label{thm:period-two-below-minimal-comparison}
Let $F=k((T))$ have characteristic two and let $K/F$ be unramified
quadratic.  Let $\Pi_0$ be a twist-minimal supercuspidal representation
of $\GL_2(K)$ with positive odd Swan conductor $r_0$.
Let $\xi,\zeta:K^\times\to\C^\times$ be quasi-characters, and put
\[
 m=\Sw(\xi),\qquad h=\Sw(\zeta),\qquad
 \Pi=\Pi_0\otimes(\xi\circ\det_K),\qquad \eta=\xi^{-1}\zeta.
\]
Assume that the leading residue of $\xi$ lies outside $k$ and that
\[
                         2h<r_0,\qquad m\le r_0<2m.
\]
Let $\pi=\operatorname{ind}^{\mathrm{alg}}_{K/F}\Pi$, let
$\Sigma_\pi=\Ind_{W_K}^{W_F}\rec_{2,K}(\Pi)$, and let $\tau_\eta$
be the quadratic supercuspidal representation with parameter
$\Ind_{W_K}^{W_F}\eta$.  Then
\[
 \begin{aligned}
 L(s,\pi\times\tau_\eta)
   &=L(s,\Sigma_\pi\otimes\rec_{2,F}(\tau_\eta))=1,\\
 \eps(s,\pi\times\tau_\eta,\psi)
   &=\eps(s,\Sigma_\pi\otimes\rec_{2,F}(\tau_\eta),\psi)
 \end{aligned}
\]
for every $s$ and every nontrivial additive character $\psi$ of $F$.
This includes every tame or unramified residual quasi-character
$\zeta$ of Swan conductor zero.
\end{theorem}

\begin{proof}
Use the notation and conductor calculation of
\S\ref{subsec:rev-found-regular-trace}. Put \(Q=q^2\) and
\[
 \begin{gathered}
 j=(r_0+1)/2,\qquad D=m-j,\qquad s_0=2D+1,\qquad
 \varpi_E=T^{-D}\rho,\\
 m=2\ell-1+\kappa,\quad \kappa\in\{0,1\},\qquad
 a=\ell-D,\qquad b=\ell+\kappa .
 \end{gathered}
\]
Here \(D\ge0\), \(a\ge1\), \(h\le j-1\), and \(v_E(\varpi_E)=1\).
Since \(2h<r_0\), the residual factor \(\mathcal E_\zeta\) is one.
We must prove the first equality in
\begin{equation}
 \Delta_A=\Delta_W=\xi_E(\rho)^{-1}\eta(B_\Phi)^{-1}.
 \label{eq:period-two-low-comparison-value}
\end{equation}

We use the type groups \(J,H^1\), compact Whittaker function
\(W_0\), and projected vector \(W_4\) constructed in the proof of
Lemma~\ref{lem:integral-period-two-companion-vector}, with the present
parameters. The companion change to the polynomial defined by
\(X=T^m(C+V)\) is permitted by
Lemma~\ref{lem:companion-vector-independence}.
The projection is \eqref{eq:period-two-low-projection}.

Let $W_2$ be the value-one compact Whittaker function of
$\tau_\eta$ for the opposite generic character.  Write
\[
 J_{\mathrm{test}}^0=M_{\OO_K^\times}\mathsf K_\ell^{(2)},
 \qquad
 P_0(H)=\begin{pmatrix}0&I_2\\H&0\end{pmatrix},
\]
where $M_z$ denotes multiplication by $z$ in the basis $(1,X)$.
The rank-two Rankin--Selberg functional equation, with the original
quotient measures, now gives
\begin{equation}
 \Delta_A=q^{s_0+\kappa}\omega_{\tau_\eta}(T)^{-s_0}
 \sum_{j_{\mathrm{test}}\in\mathcal J_{s_0}}
 W_4(P_0(T^{-s_0}j_{\mathrm{test}}))W_2(j_{\mathrm{test}}),
 \label{eq:period-two-low-rs-sum}
\end{equation}
where
\[
 \mathcal J_{s_0}=
 (N_2\cap J_{\mathrm{test}}^0)\backslash
 \left\{j_{\mathrm{test}}\in J_{\mathrm{test}}^0:
 T^{s_0}j_{\mathrm{test}}^{-1}e_1
   \equiv\operatorname{col}(B_\Phi)\pmod{T^\ell}\right\}
 /\mathsf K_b^{(2)}.
\]
Here the determinant shell is $s_0$, its column volume is
$q^\kappa$, and the original quotient volume cancels.
This is the same unfolding used in
Propositions~\ref{prop:odd-order-two-adjacent}
and~\ref{prop:even-order-two-adjacent}, before their subsequent
support restrictions.

Put $v_*=T^{s_0}/B_\Phi$.
Representatives have the form
$j_{\mathrm{test}}=M_{v_*}M_{\varkappa} {\varkappa}_H$, with ${\varkappa}$ a unit modulo
$U_K^\ell$.  Its preliminary restriction is
${\varkappa}\in U_K^{\ell-s_0}$ if $\ell>s_0$.
For odd $m$, ${\varkappa}_H=I$; for even $m$, write ${\varkappa}_H=I+T^\ell H$.
The middle quotient then has
$q^3$ classes from $\mathsf K_\ell^{(2)}/\mathsf K_{\ell+1}^{(2)}$.
Its denominator is the conjugate upper-root group of order $q$;
the two Whittaker characters cancel on it.
The exact companion identity is
\[
 P_0(T^{-s_0}j_{\mathrm{test}})
   =n_{\tr}M_\rho^{-1}\diag(M_{\varkappa} {\varkappa}_H,I_2),
 \qquad n_{\tr}\in N,\quad\psi_N(n_{\tr})=1.
\]
Indeed, if
$\Phi=g_m^2+(a_{g,0}+a_{g,1}Z)g_m+b_{g,0}+b_{g,1}Z$, then the upper-right
block of $M_\rho$ is $M_{B_\Phi}(I+a_{g,1}E_{12})$ and the
lower-right block has $(2,1)$-entry $a_{g,1}$.
The upper transport has simple-root sum $a_{g,1}+a_{g,1}=0$.

Since $M_\rho\in J$, a term can be nonzero only if
\[
 g=M_\rho^{-1}\diag(M_{\varkappa} {\varkappa}_H,I)U_YM_\rho\in NJ.
\]
Its determinant is a unit.  In a decomposition
$g=ne\,{\varkappa}_J$, with $e\in E^\times$ and
${\varkappa}_J\in U_{\mathfrak B}^jU_{\mathfrak A^-}^m$,
the determinant therefore makes $e$ a field unit and $n$
chain preserving.

Modulo the radical, conjugation by $\varpi_E$ interchanges
the two graded $K$-lines, so $g$ has diagonal blocks
$I,M_{\bar {\varkappa}}$.  A field unit has the same residue multiplier
on both lines.  The first diagonal block forces this multiplier
to be one, because an upper unipotent field multiplier fixes $1$.
The second then forces $\bar {\varkappa}=1$.
If $i=v_K({\varkappa}-1)$ satisfies $1\le i<a$, the first nonzero class
has even grade $2i<2a-1$ and $2i<j$, with diagonal blocks
$(0,M_{\bar u})$, $\bar u\ne0$.
The exterior and middle increments are deeper.
Applying $n^{-1}$ to $g(1)$ puts $e$ in $U_E^{2i}$,
and then $n$ in $U_{\mathfrak A^-}^{2i}$.
At this grade a field increment is the same scalar on both
lines, while the diagonal increments of $n$ are strictly upper
triangular.  The zero block forces that scalar to vanish;
the other block would make a nonzero field multiplier strictly
upper triangular.  This is impossible.  Hence
\[
                              {\varkappa}\in U_K^a .
\]
These units already satisfy the original column condition,
since $a>\ell-s_0$.

Now $g-I$ starts at grade $g_{\min}=2a-1$.
The same evaluation at $1$ puts its field and unipotent
increments at this grade.  Transferring them to the split flag
costs at least $g_{\min}+s_0=m+1-\kappa$.
Modulo $\frP^m$ one can consequently write $g=nC_1$,
where $C_1$ is $K$-linear and $C_1-I$ has positive grade.
The middle matrix disappears at this precision.

Let $N_\varpi=N_{E/K}(\varpi_E)$ and
$P_\varpi=\Tr_{E/K}(\varpi_E)$, so
$v_K(N_\varpi)=1$ and $P_\varpi\in T\OO_K$.
In split coordinates
\[
 \boldsymbol\Pi=M_{\varpi_E}
     =\begin{pmatrix}0&M_{N_\varpi}\\I&M_{P_\varpi}\end{pmatrix}.
\]
For $U=T^aY$, the split representative
$\widetilde g\equiv g\bmod\frP^m$ satisfies the exact
identities
\begin{equation}
 \begin{aligned}
 \widetilde g&=\boldsymbol\Pi^{-1}
    \begin{pmatrix}M_{\varkappa}&M_{\varkappa}U\\0&I\end{pmatrix}\boldsymbol\Pi,\\
 \widetilde g_{21}&=M_{N_\varpi}^{-1}M_{\varkappa}U,\qquad
 \widetilde g_{22}-\widetilde g_{21}M_{P_\varpi}=M_{\varkappa} .
 \end{aligned}
 \label{eq:period-two-low-split-bottom}
\end{equation}
Thus
\[
 M_{\varkappa}\equiv n_{22}
     \bigl((C_1)_{22}-(C_1)_{21}M_{P_\varpi}\bigr)
                         \pmod{T^{\lceil m/2\rceil}}.
\]
The second factor is a unit $K$-multiplier.
Consequently $n_{22}$ is $K$-linear to this precision; being
upper unipotent and fixing $1$, it is the identity.
Equation~\eqref{eq:period-two-low-split-bottom} makes the lower
block $K$-linear through every digit below grade $m$.
Its cutoff is $T^{\ell-1}$ for odd $m$ and $T^\ell$ for even
$m$, whereas it starts at $T^{a-1}$.
Therefore
\[
                   Y=M_z\pmod{T^{D+\kappa}}.
\]
The congruence for \(Y\) retains every product of shallow increments.

For the principal-unit average, put $D_-=\lfloor D/2\rfloor$ and $D_+=\lceil D/2\rceil$, and set
\[
 d_U=\begin{cases}\ell-D_+,&\kappa=0,\\
                 \ell-D_-,&\kappa=1.
   \end{cases}
\]
For $L_w=\diag(M_{1+T^{d_U}w},I)$, the split
$K$-linear lift has grade $2d_U\ge j$.
Its flag discrepancy has grade $2d_U+s_0\ge m+1$, and its mixed
products have grade $4d_U+s_0>2m$.  Hence $L_w\in H^1$.
The scalar law of the interior type and the ordinary trace on
the discrepancy give
\begin{equation}
 \theta(L_w)=\xi(1+T^{d_U}w)\psi_K(T^{d_U}Vw),
 \qquad
                  \theta(L_w)\eta(1+T^{d_U}w)=1.
 \label{eq:period-two-low-unit-scalar}
\end{equation}
Here the upper-left block of $A$ is exactly $M_X$.
Also $h\le m-D-1$ implies
$d_U\ge\lfloor h/2\rfloor+1$, so the displayed additive term is
the restriction of $\zeta$ at this depth.

Average the existing test domain with probability measure over
$U_K^{\ell-D_+}/U_K^\ell$ for odd $m$, and over
$U_K^{\ell-D_-}/U_K^{\ell+1}$ for even $m$.
The last unit digit in even parity already belongs to the middle
quotient.  These are permutations of the domain in
\eqref{eq:period-two-low-rs-sum}; no cardinality is added.
The bounds on $D$ give $2d_U\ge\ell$ in odd parity and
$2d_U\ge\ell+1$ in even parity, so these quotients are additive
modules in the coordinate $w$.

The exact commutation
\[
 L_w n_+(T^aM_z)
 =n_+(T^aM_z)n_+(T^{a+d_U}M_{wz})L_w
\]
leaves, by \eqref{eq:period-two-low-unit-scalar}, the character
\[
 \begin{cases}
 \psi_K(T^{1-D_+}p_X^{-1}wz),&\kappa=0,\\
 \psi_K(T^{-D_-}p_X^{-1}wz),&\kappa=1.
 \end{cases}
\]
The additional root has grade at least $j$; its flag error
and mixed products are controlled by
\eqref{eq:period-two-low-mixed-bound}.
It belongs to $N\cap H^1$ and acts by its exact generic
character.  The trace pairing is perfect, so orthogonality
forces
\[
 z\in
 \begin{cases}
 T^{D_+}\OO_K/T^D,&\kappa=0,\\
 T^{D_-+1}\OO_K/T^{D+1},&\kappa=1.
 \end{cases}
\]
These retained roots have smallest grades
$m-2D_-$ and $m-2D_++1$, respectively, both at least $j$.
Their flag errors start at grade at least $m+1$.
They therefore act by the generic weight and cancel the
weight in \eqref{eq:period-two-low-projection}.

Write ${\varkappa}=1+T^ay$, with $y$ modulo $T^D$.
After removing the roots, a first nonzero digit of $y$ of
valuation $i$ gives conjugate diagonal grade $2a+2i$.
It is below $j$ if $i<D_-$ in odd parity or $i<D_+$ in
even parity.  Equation~\eqref{eq:period-two-low-mixed-bound} then
forces the two diagonal blocks to have the same surviving digit, so
all such nonzero digits are excluded.  Each remaining unit has depth at least $d_U$,
and its scalar cancels by
\eqref{eq:period-two-low-unit-scalar}.
Thus for $\kappa=0$ there are $Q^{D_-}$ identical exterior-root
contributions and $Q^{D_+}$ identical field-unit contributions.
For $\kappa=1$ the respective numbers are $Q^{D_+}$ and $Q^{D_-}$.
Moving them past a middle representative loses no character:
the top-block unit is scalar on the quartic type,
and the corresponding field unit is scalar on the test type.

For odd $m$, the canonical normalizer formula
\eqref{eq:adjacent-odd-normalizer} gives
\[
                    W_0(M_\rho^{-1})=-q^{-1}\xi_E(\rho)^{-1}.
\]
Its stated scope is every $r_0<2m$: the minimal product traces
have positive valuation on the normalized upper quotient,
and $\varpi_E$ commutes with the parameter.
Our preceding generic-line calculation identifies precisely
that normalized generic vector; no support or Mellin assertion requiring
$r_0<m$ is being applied.

For even $m$, let $v_{\xi,1}\otimes v_{\xi,2}$ be the
generic unit vector in the two $q$-dimensional planes.
The top-block middle action has ordinary character reciprocal
to the quadratic test, because $A_{11}=M_X$.
Its radical character is reciprocal as well:
restrict \eqref{eq:period-two-low-unit-scalar} to $U_K^\ell$.
In the present range $\zeta$ need not be trivial there;
its ordinary character is exactly canceled by the $V$-term.
Heisenberg uniqueness therefore identifies the test with the
contragredient of the first plane.

This identification respects the residue action.
For a residue field unit $u$, conjugation of
$H^{\mathrm{top}}=\diag(T^\ell H,0)$ differs
from its split matrix conjugate at $s_0$ further grades.
The field multiplier commutes with $\beta=C+\beta_0$,
while
\[
 \tr_F(\beta H^{\mathrm{top}})
 =T^{\ell-m}\tr_F(M_XH)
 =T^{\ell-m}\tr_F(M_XM_uHM_u^{-1}).
\]
The ordinary traces of the two conjugates are therefore equal.
After their subtraction the linear error is zero, and the mixed
products have grade above $2m$.
Thus the two actions on the full matrix algebra are
contragredient, with no additional linear character.
Their determinant-one implementations coincide: their quotient
would be an odd-order scalar character whose $q$th power is one.

Choose $a_0\in k_2^\times$ with
\[
 a_0^2=\overline{B_\Phi/T^{s_0}}
                  =\overline{N_\varpi/T},
\]
and let $\mathsf S_0$ be the prescribed determinant-one plane
operator at $a_0^{-1}$.
The residue equality follows from
$N_{E/K}(\rho)/B_\Phi=N_2/N_2^\sigma\equiv1\bmod T$,
since the leading term of $z_2$ lies in $F$.
Use the same symmetric identification as in
\eqref{eq:period-two-middle-schur-sum}. Here the flag change
again has positive grade \(s_0\), including \(s_0=1\).
The two split upper-root lines agree before the second plane
is transported by \(\mathsf S_0^{-1}\). Indeed the flag change
moves a grade-\(m\) increment only in grade \(m+s_0\) or higher.
The ordinary trace removes the resulting linear error, and the
mixed product has grade at least \(2m+s_0>2m\). Thus after
transport \(v_{\xi,2}\) is a unit scalar times
\(\mathsf S_0^{-1}v_{\xi,1}\).
The canonical negative flip and the test-unit action are
\[
 \Lambda(M_\rho^{-1})
  =-\xi_E(\rho)^{-1}
       (\mathsf S_0\otimes\mathsf S_0)\operatorname{Flip},
 \qquad
 \Lambda_{\mathrm{test}}(M_{v_*})
       =\eta(v_*)\overline{\mathsf S_0^2}.
\]
The negative sign is that of Proposition~\ref{prop:rev-found-normalizer-sign}, already
used in Proposition~\ref{prop:even-order-two-adjacent};
its complete normalized quotient, rather than that
proposition's smaller-conductor support argument, applies here.
The test rectifier is trivial on the unit $v_*$.

The finite Schur calculation
\eqref{eq:period-two-middle-schur-sum} now applies with these
verified characters and torus operators.
Writing $c_W=v_{\xi,1}^*\mathsf S_0v_{\xi,2}$, the uniform
middle average is
\[
             -q^{-1}\xi_E(\rho)^{-1}\eta(v_*)|c_W|^2.
\]
There are $q^3$ generic middle cosets, so their raw sum
is $q^3$ times this average.  In particular the last radical
unit digit has not supplied an additional factor $Q$.

For odd $m$, the numerical factors in
\eqref{eq:period-two-low-rs-sum} are
\[
               q^{s_0}q^{-4D}Q^{D_-+D_+}=q,
\]
which cancels the $q^{-1}$ in the normalizer coefficient.
For even $m$, the exponents from the determinant shell,
projection, roots, units, middle cosets, and Schur average are
\[
             (2D+2)-4(D+1)+2D_++2D_-+3-1=0.
\]
In both cases the test central character gives
\[
 \omega_{\tau_\eta}(T)^{-s_0}\eta(T^{s_0}/B_\Phi)
                         =-\eta(B_\Phi)^{-1},
\]
because $\omega_{\tau_\eta}(T)=-\eta(T)$ and $s_0$ is odd.
It cancels the canonical negative normalizer sign.
In even parity the remaining factor
\(\lvert v_{\xi,1}^*\mathsf S_0 v_{\xi,2}\rvert^2\) is one by
the line identification above. This proves
\eqref{eq:period-two-low-comparison-value} in both parities.

$D=0$ needs no extension of a smaller-conductor
lemma.  At odd $m$, the exterior and unit sets are singletons;
the determinant factor $q$ cancels the uniformizer coefficient
$-q^{-1}$, followed by the test central minus sign.
At even $m$, the exterior matrices initially run through
$M_2(k)$; support restricts them to $k_2$, and averaging the
last unit group $U_K^\ell/U_K^{\ell+1}$ forces the zero
exterior parameter.  The remaining factors are
$q^2,q^{-4},q^3,q^{-1}$, with product one.
This includes $m=r_0=1$ in odd parity and $m=2,r_0=3$ in
even parity, with every Swan-zero residual label retained.

This proves the central identity. The common normalization in
\S\ref{subsec:rev-found-regular-trace} gives all the asserted factors.
\end{proof}

\subsubsection{Quadratic tests above the minimal break and exhaustion}

\begin{theorem}[Equality of quadratic local factors]
\label{thm:period-two-full-defect-comparison}
Let $F=k((T))$ have characteristic two and let $K/F$ be unramified
quadratic.  Let $\Pi_0$ be a twist-minimal supercuspidal representation
of $\GL_2(K)$ with positive odd Swan conductor $r_0$.
Let $\xi,\zeta:K^\times\to\C^\times$ be quasi-characters, and put
\[
 m=\Sw(\xi),\qquad h=\Sw(\zeta),\qquad
 \Pi=\Pi_0\otimes(\xi\circ\det_K),\qquad \eta=\xi^{-1}\zeta.
\]
Assume that the leading residue of $\xi$ lies outside $k$ and that
$0<r_0<2h<2m$.
Let $\pi=\operatorname{ind}^{\mathrm{alg}}_{K/F}\Pi$ be the
canonical quartic representation, and let $\tau_\eta$ be the
quadratic representation with parameter $\Ind_{W_K}^{W_F}\eta$.
For the candidate
$\Sigma_\pi=\Ind_{W_K}^{W_F}\rec_{2,K}(\Pi)$, one has
\[
 \begin{aligned}
 L(s,\pi\times\tau_\eta)
   &=L(s,\Sigma_\pi\otimes\rec_{2,F}(\tau_\eta)),\\
 \eps(s,\pi\times\tau_\eta,\psi_F)
   &=\eps(s,\Sigma_\pi\otimes\rec_{2,F}(\tau_\eta),\psi_F)
 \end{aligned}
\]
for every $s$ and every nontrivial additive character $\psi_F$.
\end{theorem}

\begin{proof}
Put $j=(r_0+1)/2$ and write $m=2\ell-1+\kappa$, with
$\kappa\in\{0,1\}$.  Let $E/K$ be the ramified quadratic type
field of $\Pi_0$, let $\varpi$ be its chosen uniformizer, and let
$\lambda_0:E^\times\to\C^\times$ be the quasi-character of the
minimal type.  Set $\xi_E=\lambda_0(\xi\circ N_{E/K})$.
Choose an ordinary coefficient $T^{-m}t$ of $\xi$, with
$\bar t\in k_2\setminus k$.  We use the type parameter
$\beta=T^{-m}t+T^{-j}\varpi$, and write $V=T^{-h}v$ for the
ordinary coefficient of $\zeta$.  Define
\[
 \begin{gathered}
 A=T^m\beta,\qquad X=t+T^{m-h}v,\\
 \rho=(A-X)(A-X^\sigma),\qquad B_\Phi=\det(X-A).
 \end{gathered}
\]
Let $\Delta_A$ and $\Delta_W$ denote the automorphic and Weil central factors for $\psi_m$. Then
\begin{equation*}
 \Delta_A=\Delta_W=\xi_E(\rho)^{-1}\eta(B_\Phi)^{-1}
 \begin{cases}
  1,&h\text{ odd},\\
  \mathcal Q_\zeta(\tau_v),&h\text{ even},
 \end{cases}
\end{equation*}
where $\mathcal Q_\zeta$ and $\tau_v$ are the refinement and
characteristic element of
Proposition~\ref{prop:period-two-core-unit-contraction}.
The even factor can have either sign.

Set
\[
 \begin{gathered}
 D=m-j,\qquad c_0=h-j,\qquad\delta=m-h=D-c_0>0,\\
 a=\ell-D,\qquad b=\ell+\kappa,\qquad s_0=2\delta.
 \end{gathered}
\]
Define $\Phi(Z)=\det(Z-A)$ and $g_m(Z)=(Z-X)(Z-X^\sigma)$.
Let $M_\rho$ be the matrix of multiplication by $\rho$ on $E$ in the
$F$-basis $(1,t,\varpi,t\varpi)$.  With $p_t=t+t^\sigma$, the exact field
factorization is
\begin{equation*}
 \rho=T^\delta e_Le_H,\qquad
 e_L=v+T^{c_0}\varpi,\qquad
 e_H=p_t+T^\delta v^\sigma+T^D\varpi,
 \qquad v_K(B_\Phi)=s_0.
\end{equation*}
The multiplication matrix of $\varpi$ is
$\left(\begin{smallmatrix}0&n_{\varpi}\\1&r_{\varpi}\end{smallmatrix}\right)$,
where $v_K(n_{\varpi})=1$ and $r_{\varpi}\in T\OO_K$.
We use the Rankin--Selberg reduction with its original quotient
measures.  Its determinant shell is \(s_0\), its column volume is
\(q^\kappa\), and its common original quotient volume cancels.
Its numerical prefactor is therefore \(q^{s_0+\kappa}\).
Writing the test unit as
\[
 u_{\mathrm{test}}=(T^{s_0}/B_\Phi){\varkappa}
\]
gives the argument \(M_\rho^{-1}\mathcal E_{\varkappa}\)
in the type basis, before the test middle operators. Here
\(\mathcal E_{\varkappa}=C_{\tr}\diag(h_{\varkappa},I)C_{\tr}^{-1}\)
with \(h_{\varkappa}=M_{\varkappa}^{(X)}\) in the test basis
\((1,X)\), and \(C_{\tr}\) has columns \((1,A,\rho,A\rho)\)
in the split basis \((1,t,\varpi,t\varpi)\).
This follows from \eqref{rev-unr-polynomial} with scaling one:
the two adjacent contributions \(a_{g,1}\) cancel.
As in \eqref{eq:period-two-low-rs-sum}, the units run modulo
\(U_K^\ell\) subject to \(i=v_K({\varkappa}-1)\ge
i_0=\max(0,\ell-2\delta)\); put \(i=\infty\) at one.
In what follows write \(c=c_0\), \(Q=q^2\) and \(r=\ell-\delta=a+c\).
Use \(M_x=M_x^{(t)}\) for a multiplier in the split blocks.

\emph{The transported unit.}
Put \(e=e_Le_H\) and \(D_{\varkappa}=M_\rho^{-1}
\mathcal E_{\varkappa}M_\rho\). We keep this operator on the left
of \(M_e^{-1}\) and separate the central power \(T^{-\delta}\).
In the \(L_D\) flag write
\[
 L_D^{-1}M_\rho L_D=\begin{pmatrix}U_0&P_0'\\ S&Q_0\end{pmatrix},
 \qquad L_D^{-1}C_{\tr}=\begin{pmatrix}I&U_0\\0&S\end{pmatrix}.
\]
Then
\[
 L_D^{-1}D_{\varkappa}L_D=\begin{pmatrix}I&B_{\varkappa}\\0&H_{\varkappa}\end{pmatrix},
 \quad
 H_{\varkappa}=S V^{-1}h_{\varkappa}V S^{-1},\qquad
 B_{\varkappa}=S^{-1}Q_0(H_{\varkappa}-I),
 \quad V=I+a_{g,1}E_{12}.
\]
Indeed the first block is fixed pointwise, the induced action on
the quotient follows from the upper-right block \(M_{B_\Phi}V\)
in \eqref{rev-unr-polynomial}, and the bottom row \([S\ Q_0]\)
is fixed on the right. Multiplication by
\(\rho=T^\delta e\) gives
\[
 T^{-D}S\equiv p_t I\pmod {T^\delta},\qquad
 T^{-\delta}Q_0\equiv M_{p_tv}\pmod T .
\]
For the first congruence the coefficient of \(\varpi\) in
\(\rho\) is \(T^D(p_X+T^Dr_\varpi)\), and the change by \(L_D\)
costs at least \(D+\delta\) in the lower block.
Also \(a_{g,1}=\Tr_{E/F}A\in T^{D+1}\OO_F\).
Since \(X-t\) has depth \(\delta\), \(H_{\varkappa}\) is
conjugate to \(M_{\varkappa}\) by a matrix in \(I+T^\delta M_2(\OO_F)\).
In particular
\[
 H_{\varkappa}-M_{\varkappa}\in T^{i+\delta}M_2(\OO_F),
 \qquad T^c S^{-1}Q_0\equiv M_v\pmod T .
\]
In a left flag translation \(n_Z\) the effect of \(D_{\varkappa}\)
is exactly \(Z\mapsto ZH_{\varkappa}^{-1}\).

For odd \(m\) use the fractional average of
Lemma~\ref{lem:period-two-fractional-whittaker-average}.
For even \(m\) write the test middle quotient as \(q^{-1}\) times
the full matrix sum, the omitted upper root having \(q\) elements
and cancelling characters. Sum the radical on the right first.
Lemma~\ref{lem:even-period-two-last-unit} and
Corollary~\ref{cor:even-period-two-averaged-vector-equivariance}
give the probability average with \(R_0(1)=0\), and
Lemma~\ref{lem:period-two-retained-weyl-sum} replaces the first
pointed vector by \(\mathsf S_{\rm test}^{-1}v_\xi\), with no
additional factor. Here \(\mathsf S_{\rm test}\) is the normalized
torus action at the residue of \(u_{\rm test}\), before dualizing.
Indeed the top ordinary characters cancel by the companion block
\(X\); the radical characters cancel since \(\zeta\) is ordinary
at \(\ell\). The conjugation action on the normalized matrix
operators is the same as in the proof of
Theorem~\ref{thm:period-two-below-minimal-comparison}: the residue
basis is \((1,\bar t)\) and the determinant-one lift is unique.
The resulting vector \(w\) is independent of changes of \(\varkappa\)
by principal units. In both parities the remaining weighted
coefficient has the form
\[
 \psi_F(-T^{-j}\tr R)\,
 W_w(D_{\varkappa}g n_+(R)),\qquad g=M_e^{-1},
 \qquad R\in T^aM_2/T^bM_2 .
\]
In even parity it has the stated first-column restriction. We
denote the fractional variable by \(R\) from now on.

\emph{Support of the Schur chart.}
The next argument holds also with \(e=e_L\).
Write \(g=\left(\begin{smallmatrix}A_g&B_g\\C_g&D_g\end{smallmatrix}\right)\)
in split coordinates. Here \(C_g\) is \(T^c\) times a unit multiplier
and \(D_g\) a unit multiplier. On support the compact factor
\(j'\) of \(D_{\varkappa}g n_+(R)\in C_{\tr}N_4 C_{\tr}^{-1}J\)
has unit determinant. Its diagonal blocks are invertible modulo
\(T\), its upper-right block has positive depth and its lower-left
block is \(K\)-linear modulo \(T^{\lfloor m/2\rfloor}\).
These facts follow from the groups in
Lemma~\ref{lem:integral-period-two-companion-vector}.
On multiplying by \(L_D^{-1}\) on the left, the lower blocks give
\[
 H_{\varkappa}[C'\ \ C'R+D']=n_2[J_1\ \ J_2],\qquad
 C'=C_g+B_0 A_g,\quad D'=D_g+B_0 B_g ,
\]
where \([J_1\ J_2]\) is the bottom row of \(L_D^{-1}j'\) and
\(n_2\in S N_2 S^{-1}\). It fixes the primitive row
\(\lambda_*=(0,1)(T^{-D}S)^{-1}\) on the left.
If \(c<\lfloor m/2\rfloor\), the row \(\lambda_*J_1\)
has minimum depth \(c\). As \(D>c\), \(J_1\) is
\(K\)-linear modulo \(T^{c+1}\), so \(T^{-c}J_1\) is integral
invertible. This uses the perfect last-row pairing for \(k_2/k\).
It follows that \(n_2\) is integral. Thus \(C'R+D'\) is integral
invertible and \(v(R)\ge-c\). If \(c\ge\lfloor m/2\rfloor\),
then \(a+c=\ell-\delta\ge1\), giving both conclusions directly.
Consequently \(H=C_gR+D_g\) is integral invertible, since its
difference from \(C'R+D'\) has positive depth. In the decomposition
\(gn_+(R)=n_+(Q_R)b_R\) of
Lemma~\ref{lem:period-two-relative-left-flag}, \(v(Q_R)\ge-c\)
and \(E_R=A_g-Q_RC_g\) is integral with unit determinant.

\emph{Early digits.}
For a translation \(Z\) with \(w_0=v(Z)\ge b-c\), set \(L=H^{-1}C_g\).
The exact ordered quotient is
\[
 b_R^{-1}b_{R+Z}=
 \begin{pmatrix}(I+ZL)^{-1}&0\\
 L((I+ZL)^{-1}-I)&I+LZ\end{pmatrix},
 \qquad Q_{R+Z}-Q_R=E_R Z(H+C_gZ)^{-1}.
\]
The first matrix is ordinary. The change of the weighted
coefficient is multiplication by \(\psi_F\) of
\[
 \begin{split}
 &T^{-m}\tr([L,M_t]Z)
 +T^{-j}\tr\bigl((H^{-1}E_R-I+M_{r_\varpi}L+
                   L M_{n_\varpi} L)Z\bigr)\\
 &\hspace{6mm}+\tr\bigl(\beta'_{21}
 [f(Q_{R+Z})-f(Q_R)](H_{\varkappa}^{-1}-I)\bigr).
 \end{split}
\]
Here \(f,\beta'\) are as in Lemma~\ref{lem:period-two-relative-left-flag}.
Indeed the first line follows from the ordered quotient and the
left-root change. Its nonlinear errors have remaining depths at
least \(2b-m\) and \(2w_0+c-j\), both positive.
The lemma removes the ordinary flag correction. For the field
\(e=e_Le_H\), write \(e=u(v'+T^c\varpi)\) with \(u,v'\) units
of \(K\). In the low correction at a \(K\)-linear point the scalar
\(u\) cancels from \(Q_R,C_g/H,E_R/H\); the high calculation uses
only \(K\)-linearity. Thus the same proof applies with
\(\varkappa=1\) there. The last trace above is the extra change
of the left character caused by \(D_{\varkappa}\); its depth is
at least \(w_0+i-j\).

If \(i<r\), use \(Z=T^{j-i}M_z\), \(z\in\OO_K\).
Then \(w_0\ge b-c\) and \(j-i>a\), so all such translations
preserve the averaging restrictions. The first trace vanishes by
cyclicity. The second coefficient in parentheses is zero at \(R=0\)
by the quadratic norm identity, and at general \(R\) has depth
at least \(r\), since \(C_gR\) has that depth. In the last trace,
\(T^j\beta'_{21}\equiv p_tN_{12}\bmod T\), and the leading
change of \(f\) is \(E_0 Z D_g^{-1}\), with \(E_0=E_R|_{R=0}\).
Both outside multipliers are units. As
\(\overline{T^{-i}(H_{\varkappa}^{-1}-I)}\) is a nonzero
multiplier, the last residue is a nontrivial character of \(z\),
by the first-column trace pairing. In fact the nonzero
residue is detected by
\(\tr_k(\bar p_t N_{12}M_\alpha M_z)=\Tr_{k_2/k}(\alpha z)\)
for a unit \(\alpha\), after absorbing the two outside
multipliers. Since \(r>i\) the shift preserves the leading
digit of \(R\), and \(C_gR\) has positive depth throughout.
Translation thus kills the sum for \(i<r\), including by
periodicity if the translation is beyond the quotient. Henceforth \(i\ge\max(0,r)\), so the
last trace is invisible for every \(w_0\ge b-c\).

Write \(R=M_s+M_Y\sigma\). If \(v(Y)=i'<\ell-c\), use
\(Z=T^{m-2c-i'} M_z\sigma\). This has depth at least \(b-c>a\).
The semilinear coefficient of \(L\) is exactly
\(N_{K/F}(C_g)Y/\det_F H\), identifying \(C_g\) with its field
element. This follows by the two-dimensional adjugate formula
even if the linear part of \(H\) is singular. If \(c+i'>0\),
the low trace has depth at least \(w_0+c+i'-j=\delta\)
after subtracting its value at \(Y=0\), which is zero on a
semilinear variation. If \(i'=-c\), already \(w_0-j=\delta\).
The remaining trace is
\[
 \Psi_K\left(\bar t\,\overline{T^{-2c}N_{K/F}(C_g)/\det_F H}
     \,(z\bar Y^\sigma+\bar Yz^\sigma)\right),
 \qquad \bar Y=\overline{T^{-i'}Y}.
\]
Its alternating pairing is perfect. The leading coefficient and
\(i'\) are unchanged by the translation, so all such digits cancel.
For \(m-2c-i'\ge b\) this is pointwise vanishing by periodicity.
For \(v(Y)\ge b-c\), the same calculation with this whole
increment gives trivial character, since \(2b>m\).
These arguments may be made on the full averaging lattices:
a ball meeting support is in the unit chart, and the ordinary
quotient gives the same identities in reverse.

In even parity \(a<\ell-c\), so \(Y\) has zero first digit.
The condition \(R_0(1)=0\) forces the first linear digit to vanish
as well. Relative to the probability measure on the matrices one
digit deeper this contributes \(Q^{-1}\). We may therefore use the unrestricted
average starting at \(a_K=a+\kappa\) in both parities. Keep
\(e=e_Le_H\) throughout. There are
\(Q^c\) choices of the free late semilinear digits,
and, at even \(m\), the single remaining variable
\(Y=T^{\ell-c}y\), \(y\in k_2\).
The multiplier before summing this last variable is
\(Q^{-D}Q^c\) for odd \(m\) and \(Q^{-(D+1)}Q^c\) for even \(m\).
Explicitly, relative to probability on the full linear root,
the initial semilinear probability contributes \(Q^{-(b-a_K)}\)
per digit string. There are \(Q^c\) late choices, and in even
parity the projection has already contributed \(Q^{-1}\).
This gives the stated multipliers since \(b-a_K=D\).
The linear root has probability measure from \(a_K=j-\ell+1\)
to \(b\). Its digit at \(\ell\) in even parity acts by the generic
character, since \(n(T^\ell\OO_K)\subset 1+\frP_K^j\).
It can be removed with probability one.

\emph{Principal units and the last middle digit.}
Put \(n=\lfloor h/2\rfloor,\ d_0=n+1,\ d_*=j-n\).
We verify the deep-unit projection for the actual transported
operators. For \(\nu\in U_K^{d_0}\) use
\(\mathcal E_\nu n_R=n_{h_\nu R+A_\nu}K_\nu\)
as in \eqref{eq:even-whittaker-affine-reindexing}.
Use the unrestricted average before discarding any of its
semilinear digits: the affine shift has depth
at least \(d_0-c\ge a_K\), and \(d_0\ge r,i_0\).
The diagonal \(\diag(M_\nu,I)\) belongs to \(1+\frP_K^j\).
The difference of \(K_\nu\) from this diagonal has depth at
least \(\delta+d_0\ge b\). The mixed trace is invisible since
\(\delta+2d_0>m\). Thus \(K_\nu\) acts by \(\xi(\nu)\)
times the ordinary trace character of the difference. By
\eqref{eq:even-test-ordinary-trace}, with \(h_\nu\) in place of
\(h_x\), the constant exponent after reindexing cancels against
\(\eta(\nu)\); replacing \(A_\nu\) by \(h_\nu^{-1}A_\nu\)
costs at least \(2d_0-c-j>0\). What remains is the character
\[
 \psi_F\bigl(\tr(\beta'_{21}(h_\nu^{-1}-I)R)\bigr).
\]
Passing from the flag to the fractional variable costs at least
\(d_0+D+2a_K-j>0\). This weight is unchanged on every late
translation used above, since \(d_0+\ell-c-j>0\). Thus one
can first eliminate the early semilinear digits. On the remaining
domain it is \(\psi_K(T^{-j}(\nu^{-1}-1)s)\):
use \(T^j\beta'_{21}=p_tN_{12}+O(T^{D+1})\) and
\(\delta+d_0+a_K-j>0\). Hence the weighted calculation retains precisely
\(s\in T^{d_*}\OO_K\) by orthogonality, with multiplier one
since \(Q^{\ell-d_0}Q^{a_K-d_*}=1\).
On this smaller domain \(c+d_*=\lceil h/2\rceil>0\).
We retain \(e=e_Le_H\) in the following calculation, so that its
action is evaluated only once. Write
\(e=u(v'+T^c\varpi)\). Then
\[
 u=p_X+T^Dr_\varpi,\qquad
 uv'=p_t v+T^\delta N_{K/F}(v)+T^{D+c}n_\varpi,
 \qquad v'\equiv v\pmod {T^\delta}.
\]
In particular \(\bar u=\bar p_t\in k^\times\). In the proof of
Lemma~\ref{lem:root-translate-field-action}, replacing \(v\) by
\(v'\) and multiplying the field element by \(u\) leaves the
commutator bounds and the critical residue unchanged. More
precisely, for every vector \(w'\) of the type and
\(s\in T^{d_*}\OO_K\) we have
\[
 \pi(M_e^{-1}n_+(M_s))w'
 =\xi_E(e)^{-1}\chi_h(s)\,
   \pi(n_+(M_s))U(\bar e)^{-1}w'.
\]
Indeed the commutator acts on the whole type space by the
minimal trace, and its determinant is one. The residue
operator here is the one separated in
Definition~\ref{def:period-two-unit-average}. At odd \(m\)
it fixes the constant pointed function: multiplication by
\(\bar e^{1-q}\) permutes its arguments, with determinant
one by odd order, giving the normalized torus lift.
At even \(m\) we retain this operator on both planes.
In particular no determinant correction for the transported
\(D_{\varkappa}\) outside the split subgroup is being made.

At even \(m\) compare \(M_s\) with \(M_s+Z\),
\(Z=T^{\ell-c}M_y\sigma\).
The ordered quotient of the two \(b_R\)'s now has diagonal
middle classes \(z_1=y/\bar v^\sigma,\ z_2=y/\bar v\), since
\(T^{-c}L\equiv M_v^{-1}\bmod T\).
Its lower increment is ordinary. The linear low trace vanishes
on the semilinear increment and the nonlinear low terms have
remaining depth at least \(2\ell-c-j=\delta\).
The quadratic high trace from \((ZL)^2\) in the first block is
\(\omega_{\rm mid}(z_2)=\Psi_K(\bar t N(z_2))\).
All further high products have depth greater than \(m\).
For the flag correction the two diagonal increments of
\eqref{eq:period-two-left-relative-factor} have depth at least
\(\ell+\delta\), so they are ordinary. The high linear
correction vanishes by \(K\)-linearity at \(M_s\).
In \eqref{eq:period-two-left-low-remainder} the first term has
remaining depth at least \(D+d_*+\ell-c-j>0\);
the second has the same gain since \(c+d_*>0\).
Both nonlinear errors have remaining depth at least \(2\delta\).
The extra left trace involving \(H_{\varkappa}^{-1}-I\)
has depth at least \(i-r\). At equality its residue depends
only on \(y,\varkappa\) and the fixed field data, because
\(c+d_*>0\). We keep this possible factor until the next
orthogonality. Thus the middle operator on the right of the
coefficient is \(\mathsf D(z_1)\otimes\mathsf D(z_2)\)
with the indicated phase, independently of \(s\).

It remains to sum in \(s\). With the middle operator retained,
move \(M_e^{-1}\) past \(n_+(M_s)\) by the commutator just
computed. Its normalized value is \(\chi_h(s)\) of
\eqref{eq:period-two-core-field-word}; the commutator has
determinant one. The resulting translation through
\(D_{\varkappa}\), after cancellation of the averaging character,
has value
\[
 \psi_F\bigl(\tr(\beta'_{21} M_s(H_{\varkappa}^{-1}-I))\bigr)
     =\psi_K(T^{-j}s\,b_{\varkappa}),\qquad
 b_{\varkappa}\equiv \varkappa^{-1}-1\pmod{T^{i+1}\OO_K}.
\]
Indeed in \(n_+(M_s)=n_{f(M_s)}d(M_s)\) the right factor is
ordinary since \(D+d_*=m-n\ge b\). Its ordinary value restores
the original split root character up to terms of depth
\(D+2d_*-j=m-2n>0\), also the error from replacing \(f(M_s)\)
by \(M_s\) in the extra trace. The congruence follows by
the first-column trace pairing and \(H_{\varkappa}\equiv
M_{\varkappa}\bmod T^{i+\delta}\).

Orthogonality as in Proposition~\ref{prop:period-two-core-unit-contraction}
therefore imposes \(i\ge k_*=\lceil h/2\rceil\), also by
periodicity at an empty quotient. In particular \(i>r\) at
even \(m\), so the extra middle phase just retained is one.
On this unit domain, factor \(D_{\varkappa}\) in the flag into
the upper root \(B_{\varkappa}H_{\varkappa}^{-1}\) followed by
\(\diag(I,H_{\varkappa})\). The latter, returned to split
coordinates, differs from \(\diag(I,M_{\varkappa})\in1+\frP_K^j\)
by a matrix of depth \(\delta+i\ge b\). The mixed ordinary
trace from the lower block is invisible since \(D\ge\delta\)
and the upper-right coefficient of \(\beta\) has depth at
least \(1-j\). In the diagonal block the only possible critical
product is proportional to
\[
 T^{-m}\tr\bigl(M_t(M_{\varkappa}-I)(H_{\varkappa}-M_{\varkappa})\bigr).
\]
It has zero residue: in the last difference the first term is a
commutator with \(M_{\varkappa}\), and the remainder has depth
\(i+2\delta\). Thus the ordinary trace of the difference and
the scalar action of the split diagonal give the complete value.

By \(\tr(\beta(D_{\varkappa}-I))=
\tr(\beta(\mathcal E_{\varkappa}-I))=T^{-m}\Tr_{K/F}(X(\varkappa-1))\),
the scalar after multiplying by \(\eta(\varkappa)\) is
\[
 \zeta(\varkappa)\psi_K(T^{-h}v(\varkappa-1))\,
 \psi_F\bigl(\tr(\beta'_{21}B_{\varkappa}(H_{\varkappa}^{-1}-I))\bigr).
\]
The last trace has depth at least \(2i-h\). At equality,
\(h=2n,\ \varkappa=1+T^n x\); its character is
\(b_v(x,x)\) by the leading value of \(T^cS^{-1}Q_0\).
Hence the critical unit weight is \(\mathcal Q_\zeta(x)\).
For \(s=T^{j-n}vz\) the variable character is \(b_v(x,z)\)
and the commutator contributes \(b_v(z,z)\). The sum
\(Q^{-1}\sum_{x,z}\mathcal Q_\zeta(x)b_v(x,z)b_v(z,z)\)
is \(\mathcal Q_\zeta(\tau_v)\). At odd \(h\) the surviving
unit quotient has one element and the value is one.

Finally at even \(m\) use the split planes for
\((1,t,\varpi,t\varpi)\), without the second-plane rescaling
used for the symmetric flip. Both pointed vectors can be taken
equal to \(v_\xi\). Indeed \(L_D\) has positive grade and
\(T^{-D}S\) has rational scalar reduction, so the two normalized
upper-root subgroups reduce to the same \(kE_{12}\), with
trivial character after division by the ordinary trace. Their
radical refinements agree by the determinant character.
Let \(\mathsf S\) be the normalized torus operator at \(\bar v^{-1}\). The field action of \(e^{-1}\)
after removal of its scalar is \(\mathsf S\otimes\mathsf S\),
since \(\bar u\) is rational. The test operator is \(\mathsf S^2\)
because \(\overline{T^{s_0}/B_\Phi}=(\bar p_t\bar v)^{-2}\)
and \(\varkappa\) has residue one. Conjugation gives
\(\mathsf S\mathsf D(z_1)=\mathsf D(z_2)\mathsf S\).
Using \(\mathsf D(z)^*=\omega_{\rm mid}(z)\mathsf D(z)\)
and \(\sum_z\mathsf D(z)v_\xi v_\xi^*\mathsf D(z)^*=qI\),
the final middle contraction is
\[
 \sum_z\omega_{\rm mid}(z)
 (v_\xi^*\mathsf D(z)\mathsf S^{-1}v_\xi)
 (v_\xi^*\mathsf S\mathsf D(z)v_\xi)=q .
\]
Thus the complete measure multiplier is \(Q^{-D+c}=q^{-2\delta}\)
at odd \(m\) and \(qQ^{-(D+1)+c}=q^{-2\delta-1}\) at even \(m\).

The remaining field scalar is \(\xi_E(e_Le_H)^{-1}\),
and the residual factor is \(\mathcal Q_\zeta(\tau_v)\)
at even \(h\) and one at odd \(h\). The valuation of
\(\rho\) in \(E\) is even, so only the unit action of the
normalized field operator has entered.

Finally \(q^{s_0+\kappa}\) cancels the complete averaging factor.
The remaining central and field values are
\[
 \omega_4(T)^{-\delta}
 \omega_\tau(T)^{-s_0}
 \eta(T^{s_0}/B_\Phi)\,
 \xi_E(e_Le_H)^{-1}.
\]
The canonical order-two convention gives
\(\omega_4(T)=\xi_E(T)\) and
\(\omega_\tau(T)=-\eta(T)\).
Since \(s_0=2\delta\), the sign from \(\omega_\tau(T)=-\eta(T)\) is one, and the expression is
exactly \(\xi_E(\rho)^{-1}\eta(B_\Phi)^{-1}\).
This gives the asserted value of $\Delta_A$.

Since \(r_0<2h\), the residual factor \(\mathcal E_\zeta\)
of \S\ref{subsec:rev-found-regular-trace} is one at odd \(h\)
and \(\mathcal Q_\zeta(\tau_v)\) at even \(h\). Thus
\(\Delta_A=\Delta_W\) in both parities. The common conductor
and determinant there give the asserted normalizations.
\end{proof}

\subsubsection{Completion of the unramified quadratic comparisons}
\label{sec:shared-unramified-assembly}

\begin{corollary}[All matching quadratic tests]
\label{cor:matched-quadratic-exhaustion}
For every pair in either family of
Definition~\ref{def:matching-quadratic-families}, the Rankin--Selberg and Weil local factors agree.
\end{corollary}
\begin{proof}
Apply the individual comparisons in Remark~\ref{tab:matched-unramified-tests}.
For the quartic field, absorption covers \(h\le h_0\). For \(h>h_0\)
use the strict half range if \(2h<m\), and interpolation if
\(2h_0\le m\le2h\), including both possible equalities. Otherwise
\(D=m-h_0<\ell=\lceil m/2\rceil\), and \(D\ge2\delta\), with
\(\delta=m-h\), is equivalent to \(2h\ge m+h_0\).
This gives exactly the two remaining ranges.
For period two, \(r_0\) odd separates \(r_0<2h\) from \(2h<r_0\).
In the latter case split at \(r_0=m\), placing equality in
Theorem~\ref{thm:period-two-below-minimal-comparison}.
All these comparisons use the indicated complete labels.

For the dual identities the matching family is closed under
inverting the test. Indeed \(\eta^{-1}=\xi^{-1}(\xi^2\zeta^{-1})\),
and \(\Sw(\xi^2)<m\) since the last unit quotient has exponent two.
Thus the new residual label still has Swan conductor below \(m\),
although it may fall in a different range.
The functional equation at the inverse test gives the comparison
with the dual source as in Lemma~\ref{rev-all-normalizations}.
\end{proof}

\begin{corollary}[Unramified quadratic tests]
\label{cor:unramified-quadratic-exhaustion}
Let $F$ have characteristic two and let $K/F$ be unramified quadratic.
Let $(\pi,\Sigma_\pi)$ be a canonical quartic pair of integral depth
$m\ge0$ as in Definition~\ref{def:integral-quartic-pairs}.
Let $\eta$ be any regular quasi-character of $K^\times$, put
$h=\Sw(\eta)$, and let
$\rec_{2,F}(\tau_\eta)=\Ind_{W_K}^{W_F}\eta$.
Then, for every $s$ and every nontrivial additive
character $\psi$,
\[
 \begin{aligned}
 L(s,\pi\times\tau_\eta)
   &=L(s,\Sigma_\pi\otimes\rec_{2,F}(\tau_\eta)),\\
 \eps(s,\pi\times\tau_\eta,\psi)
   &=\eps(s,\Sigma_\pi\otimes\rec_{2,F}(\tau_\eta),\psi).
 \end{aligned}
\]
The comparisons hold also for the duals, and both Euler factors
are one.
\end{corollary}
\begin{proof}
We apply Lemma~\ref{lem:unramified-quadratic-test-reduction}.
Corollary~\ref{cor:matched-quadratic-exhaustion} supplies the
matching data for both families, and
Theorem~\ref{thm:depth-zero-quartic-quadratic} supplies the
depth-zero case. These inputs include all spectral parameters,
additive characters and dual factors.
\end{proof}

\section{Quadratic tests at primitive and integral period-two minima}\runningguide{Part \thepart\quad\S\thesection\qquad Quadratic tests at primitive and integral period-two minima}
\label{sec:period-two-primitive-integral-tests}

Keep the inducing labels and scalar normalizations of Section~\ref{rev-period-section}. The following comparisons treat the primitive half-integral minimum and the ramified tests at an integral minimum.

\subsection{Quadratic tests at a primitive half-integral minimum}

We use the equal-rank factor of
Lemma~\ref{rev-period-arithmetic}. It applies when the two type
fields have different leading residues at a common break.
For a coefficient \(b\) in a finite type field \(L/F\) write
\(f_b(Z)=N_{L/F}(Z+b)\).

\begin{proposition}\label{rev-period-resultant}
Suppose \(X=T^a\beta\) has
\(\overline{X^2/T}\notin k\). Let \(\tau\) be scalar-minimal
ramified of Swan \(r_\tau=2t-1\), with ordinary coefficient
\(\beta_\tau\) and field label \(\vartheta_\tau\).
Write \(\lambda_0\) for the interior label on \(P^\times\),
\(r=2a-1\), and \(g_\tau(Z)=N_{F[\beta_\tau]/F}(Z+\beta_\tau)\).
The arithmetic target is
\begin{equation}\label{rev-period-resultant-factor}
 q^{4\max(r,r_\tau)(1/2-s)}
 \lambda_0\bigl(g_\tau(\beta)\bigr)^{-1}
 \vartheta_\tau\bigl(f_\beta(\beta_\tau)\bigr)^{-1}.
\end{equation}
\end{proposition}
\begin{proof}
We apply the second case of Lemma~\ref{rev-period-arithmetic} and the automorphic equal-rank formula of Lemma~\ref{lem:native-quadratic-resultant} over \(K\). Finally the normalized unramified quadratic lift of \(\vartheta_\tau\)
contains the unramified sign on \(K[\beta_\tau]\).
The second field argument before its norm has valuation
\(-2\max(r,r_\tau)\), so the value of this character there is one.
Taking the norm gives the second argument of
\eqref{rev-period-resultant-factor}.
\end{proof}

\subsubsection{Lower unramified tests}
\label{rev-period-calc-4}

For the next five propositions the period-two pair has the
coefficients and field characters of Proposition~\ref{rev-period-extraction}.
The interior type over the unramified quadratic field \(K\) has minimal
Swan conductor \(2a-1\), with \(a\ge1\). Its uniformizer \(X=T^a\beta\)
has \(\overline{X^2/T}\in k_2\setminus k\). The quartic and interior
breaks are both \(a-\tfrac12\). We call this the primitive case.

For the following endpoint formulas write \(r=2a-1\),
\(D_0=K[X]\), and let \(\vartheta_\pi\) be the full field
character of the quartic type on \(D_0^\times\). Set
\[
 f_\beta(Z)=N_{D_0/F}(Z+\beta),\qquad
 g_C(Z)=(Z+C)(Z+C^\sigma)\quad(C\in K).
\]

\begin{proposition}[An unramified quadratic test below a primitive source]\label{rev-period-prop-4}
For the primitive period-two pair, let \(\tau_\eta\) be induced
from a regular character \(\eta\) of \(K^\times\) with Swan
conductor \(h<a\). Choose an ordinary coefficient \(C\) generating
\(K/F\); for \(h=0\), take an integral generator. Then
\begin{equation}\label{rev-period-eq-4-2}
\eps_F(z,\pi\times\tau_\eta,\psi_F)=
    \vartheta_\pi(g_C(\beta))^{-1}\eta(f_\beta(C))^{-1}
                              q^{4r(1/2-z)}.
\end{equation}
\end{proposition}
\begin{proof}
For a lower unramified test, suppose the primitive quartic
type has tame residue degree two, ramification index two and common
coefficient \(\beta\) with the rank-two type over \(K\).
Write \(D_0=K[X]\), \(X=T^a\beta\) a uniformizer, and assume
\(\overline{X^2/T}\in k_2\setminus k\). Let \(\frP\)
be the radical for the full lattice chain \(\pp_{D_0}^i\)
over \(F\) and \(\frP_2\) the period-two quadratic radical in
\S\ref{rev-unr-section}. The two primitive odd-level types are characters. Write
\(\vartheta_\pi,\lambda_0\) for their respective field labels on
\(D_0^\times\). The groups are \(D_0^\times(1+\frP^a)\)
and its analogue over \(K\), with ordinary coefficients \(\beta\)
for \(\psi_F,\psi_K\). In particular their restrictions agree on
\(U_{D_0}^a\) by trace transitivity. This also gives a concrete pair
by restricting the specified quartic character type to the \(K\)-linear
group and compactly inducing there.

Let \(h=\Sw\eta<a\), \(C\) an ordinary coefficient for
\(\eta\) in \(K\), and \(A=T^a C\). For \(h=0\) an integral generator
may be used for \(C\). If the ordinary coefficient does not generate
\(K\), vary it in its ordinary coset so it does. Put
\[
 g_C(Z)=(Z+C)(Z+C^\sigma),\quad f_\beta(Z)=N_{D_0/F}(Z+\beta),
 \quad g_A(Z)=Z^2+pZ+n,\quad Y'=g_A(X)/T .
\]
Write \(\Phi_X(Z)=N_{D_0/F}(Z+X)\) and \(B=T^{-2}\Phi_X(A)\).
We now compute the quartic JPSS factor in \eqref{rev-period-eq-4-2}.
In proving \eqref{rev-period-eq-4-2} with the quadratic Whittaker vector below, take
\(H_\eta=T^h C\) of degree-two residue for \(h>0\) (or an integral
primitive generator for \(h=0\)). Thus the positive-depth calculation
here concerns tests with nonscalar leading coefficient. We return to the choice of coefficient and to scalar leading terms below.

The basis \((1,X,Y',XY')\) is integral. In the two successive
graded layers its generators differ by the quadratic residue
\(\overline{X^2/T}\). Its weights are \((0,1,0,1)\).
Multiplication by \(X\) is Hessenberg with subdiagonal \((1,T,1)\),
and upper-left block \(G=M_A\) in the basis \((1,A)\).
Set \(\psi^\circ(n_4)=\psi_a(n_{12}+T n_{23}+n_{34})\).
The quartic seed is \(\psi^\circ(n_4)\Lambda_\pi(j)\) on
\(N_4J_\pi\), extended by zero. Indeed for any nonzero covector
\(l\), the elements \(M_e {\varkappa}\in J_\pi\) fixing \(l\) have
\(e\in U_{D_0}^a\). To see this write the element as
\((1+Y)M_e\); then \(l(M_{e^{-1}}-I)=lY\).
If \(v_{D_0}(e^{-1}-1)=c<a\), this would give
\(l(\pp_{D_0}^{i+c})\subset l(\pp_{D_0}^{i+a})\)
for all \(i\), impossible since every two steps multiply the
nonzero image ideal by \(T\). On the intersection with \(N_4\) the
ordinary law is exactly \(\psi^\circ\). On the mirabolic the support
is \(N_4(1+\frP^a)\) intersected with that group.

Put \(d=a-h\), \(Q=\diag(1,T^d)\).
In the \((1,H_\eta)\) basis take the quadratic type Whittaker seed
with opposite character, value one at 1, and the ordinary law
on \(K_{\lfloor h/2\rfloor+1}\). For a tame test this is the
inflated finite Whittaker vector, right invariant by \(\mathsf K_1\).
Conjugating its argument by \(Q\) gives \(W'_\eta\) with opposite
\(\psi_a\). Define \(l=\lceil a/2\rceil,\ b=\lfloor a/2\rfloor+1\).
In the original JPSS integral \eqref{rev-unr-jpss}, the source on
\(\diag(g,I)\) forces \(g=n_2(1+Z)\) for
\(Z\in\frP_2^a\), with value
\(\psi_a((n_2)_{12}+\tr(GZ))\).
This follows by taking the upper-left block in the mirabolic support,
and conversely inserting \(\diag(1+Z,I)\).
The two diagonal entries of \(Z\) have depth \(l\), the upper entry
depth \(b\), the lower entry depth \(\lfloor a/2\rfloor\).
From \(Q(1+Z)Q^{-1}\) remove the left upper entry
\(T^{-d}Z_{12}/(1+Z_{22})\). The lower triangular factor lies
in the original quadratic ordinary group. In its trace pairing
the lower and diagonal terms give \(T^d N(H_\eta)Z_{21}\) and
\(\Tr(H_\eta)Z_{22}\) for \(\psi_h\); quadratic
row corrections are invisible by \(b+l=a+1\).
The upper value contributes \(\psi_a(-Z_{12})\) with the opposite
character. The product is exactly \(\psi_a(-\tr(GZ))\).
The original integral is therefore the positive quotient volume
\(C_*=\vol((N_2\cap(1+\frP_2^a))\backslash
(1+\frP_2^a))\).

For the dual integral use the block identities \eqref{rev-unr-polynomial}--\eqref{rev-unr-block-trace} with
\(X\) the source operator, \(A\) the quadratic generator, and
$Y'$ from the integral basis $(1,X,Y',XY')$ and $B=\Phi_X(A)/T^2$. The coefficients of \(\Phi_X\) in degrees
\(3,2,1,0\) have depths at least \(1,1,2,2\), and \(p,n\) have
depths at least \(d,2d\). Polynomial division gives depths
at least \(1,1,2,2\) for \(a_{g,1},a_{g,0},b_{g,1},b_{g,0}\).
Thus \(J/T\in\mathfrak A_2\) and \(V_0\in N_2\cap\mathfrak A_2^\times\).
The identity \(N^\circ=P_0(M_B^{-1})M_{Y'}\) gives an upper matrix
normalizing \(\frP\), with \(\psi^\circ(N^\circ)=1\).
Also \(b_{g,0}/T^2\) is an \(F\)-unit and \(B/(b_{g,0}/T^2)\in U_K^d\).
Indeed the constant term of \(\Phi_X\) has valuation precisely two,
and all corrections to \(b_{g,0}\) have valuation at least three.

The lower block in the column argument of Lemma~\ref{rev-unr-column} can be taken with
first row \((l_1,l_2)\in T^l\OO_F\oplus T^b\OO_F\)
and zero second row. Its right ordinary value is one. Its conjugate
on the left contributes \(\psi_a(l_1 c_1+l_2 c_2)\).
Thus the column lies in \(T^b\OO_F\oplus T^l\OO_F\),
where its upper matrix belongs to \(1+\frP^a\) with trivial
ordinary value. Its self-dual volume is \(q^{a+1-b-l}=1\).

At zero column \(P_0(g)M_{Y'}\) fixes the first basis vector. Any
\(n_4 M_e {\varkappa}\) in the Whittaker support fixing \(1\) has
\(e^{-1}={\varkappa}(1)\in1+\pp_{D_0}^a\). After removal of the
upper block, the exact support is therefore
\(g=n_2(1+Z)M_B^{-1}\), \(Z\in\frP_2^a\). In particular
the determinant is a unit. On it,
\(P_0(g)M_{Y'}=\diag(I,n_2(1+Z))N^\circ\);
\eqref{rev-unr-block-trace} gives the same ordinary phase as in the original integral.
The field element \(B\) acts on the quadratic vector by
\(\eta(B)\): its scalar unit has central action, and its principal
field unit has the prescribed scalar action in the simple character
subgroup, including at the even middle level. In the tame case the
principal unit acts trivially. Thus the ratio in the transported
coordinates is exactly \(\vartheta_\pi(Y')^{-1}\eta(B)^{-1}\).
The change back \eqref{rev-unr-basis-transport}--\eqref{rev-unr-integral-transport} and additive-character transport apply
with this source and test. Here \(Y'=T^{2a-1}g_C(\beta)\) and
\(B=T^{4a-2}f_\beta(C)\). The central unramified test sign occurs to
an even power. This gives \eqref{rev-period-eq-4-2} with all Haar and spectral factors.

Over \(K\), the two ordinary scalar GJ evaluations at \(\beta+C,\beta+C^\sigma\) multiply to the right-hand side of \eqref{rev-period-eq-4-2} with \(\lambda_0\) replacing \(\vartheta_\pi\). Their additive phases
cancel in characteristic two. The scalar character factors multiply
to \(\eta(f_\beta(C))^{-1}\) by the norm. The last comparison is
therefore the concrete value of \(\delta=\vartheta_\pi/\lambda_0\)
on \(g_C(\beta)\).
Proposition~\ref{rev-period-extraction} identifies the field labels.

To remove scalar leading terms write
\(\eta=\eta_0(\chi\circ N_{K/F})\), cancelling successive ground
digits by trace duality until the leading digit is nonscalar or
the depth is zero. Here \(\Sw\chi\le h\). Transfer \(\chi\) to the
source in the pair. Its ordinary coefficient \(c\) shifts \(\beta\)
to \(\beta+c\) by Proposition~\ref{rev-period-shift}: the shift of
\(X\) is in \(T\OO_F\), and on \(1+\frP^a\) the determinant terms
of degree at least two have depth at least \(a>h\).
For an ordinary coefficient \(C_0\) of \(\eta_0\) as above put
\(C'=C_0+c\), ordinary for \(\eta\) by the quadratic norm expansion.
The two arguments for the shifted pair are exactly
\(g_{C'}(\beta),f_\beta(C')\). Their norms to \(F\) agree by taking
the determinant of \(\beta+C'\) on \(D_0\otimes_F K\) in either
order. Thus the extra field character on the source restores
precisely the missing norm twist on the test.

Finally any two choices \(C',C\) differ by \(u=C'-C\) of order
at least \(-\lfloor h/2\rfloor\). On \(D_0\otimes_F K\) put
\(y=u/(\beta+C)\). In each component its intrinsic grade is at
least \(r-2\lfloor h/2\rfloor\ge a\). The two argument ratios
are the norms of \(1+y\) to \(D_0\) and \(K\). Their increments
reach the ordinary groups at grades \(a\) and \(\lceil a/2\rceil\),
respectively. Terms of degree at least two have ground order
at least \(a\), so disappear against both coefficients.
The combined exponent is therefore the ground trace of
\((\beta+C)y=u\), zero since the algebra has rank four over \(K\).
This proves \eqref{rev-period-eq-4-2} for the stated choices,
including integral generators at depth zero.
\end{proof}

\subsubsection{Higher unramified tests and the middle Gauss factor}
\label{rev-period-calc-5}

\begin{proposition}[An unramified quadratic test above a primitive source]\label{rev-period-prop-5}
For the same primitive period-two pair, let \(\tau_\eta\) be induced
from a regular character \(\eta\) of \(K^\times\) with Swan
conductor \(h\ge a\). Let \(C\) be its ordinary coefficient,
chosen after scalar removal and recombination when its leading
residue is scalar. With the field polynomials just defined,
\begin{equation}\label{rev-period-eq-5-1}
\frac{\eps_F(z,\pi\times\tau_\eta,\psi_F)}
      {\eps_F(z,\tau_\eta,\psi_F)^4}
   =\vartheta_\pi(g_C(\beta))^{-1}
       \eta\big(f_\beta(C)/C^4\big)^{-1}.
\end{equation}
\end{proposition}
\begin{proof}
Keep the primitive source of \S\ref{rev-period-calc-4} and let \(\eta\) have integral
depth \(h\ge a\), with ordinary coefficient \(C\in K\). Choose
\(Z=T^h C\) generating \(K\), with either primitive or scalar residue.
For scalar residue remove the leading scalar digits by norm
pullbacks and recombine the coefficient as in
Lemma~\ref{lem:quadratic-companion-projector}. Put
\(\ell=\lceil h/2\rceil,\ b=\lfloor h/2\rfloor+1\).
The projected test vector of that lemma is available at every
\(h\ge a\), including \(h=a\) and even \(h\).

Write \(A=T^h\beta=T^dX,\ d=h-a\). Compare multiplication by \(A\)
in its power basis with \(A_*=J_4\) in the power basis of a nilpotent.
The first and second matrices are congruent modulo \(T\), since
\(v_{D_0}(A)=2d+1>0\). In both cases group the powers by the upper unitriangular matrix \(P\) with columns \(1,Y,g_Z(Y),Yg_Z(Y)\).
We use \(i=A,*\) to distinguish the two operators, and write
\(\widehat A_i=P^{-1}A_iP\), \(\Phi_i\) for their multiplication
polynomials. In Proposition~\ref{rev-unr-deep} formulas replace \(G\) by \(M_Z\), set
\(C_i=M_{\Phi_i(Z)}\), \(R_i=P^{-1}g_Z(A_i)P\), and
\(U_i=P_0(C_i^{-1})R_i\). Polynomial division as in \eqref{rev-unr-polynomial} gives
integral inverses, \(\psi_h(U_i)=1\) for the upper generic character,
and \(U_A\equiv U_*,\ R_A\equiv R_*\bmod T\). The upper-right block
of \(\widehat A_i\) is \(C_i e_1\mathbf r_2\); the two last-column
coefficients from polynomial division cancel in the generic value of
\(U_i\). The exact block trace identity \eqref{rev-unr-block-trace} applies without
rescaling:
\begin{equation}\label{rev-period-eq-5-2}
\tr(\widehat A_i U_i^{-1}\diag(0,Y)U_i)
                        =\tr(GY).
\end{equation}

Take the quartic seed in the basis
\((1,X,X^2/T,X^3/T)\). Its generic character has adjacent weights
\((1,T,1)\) for \(\psi_a\). The diagonal change from powers of \(A\)
to that basis is
\(D_A=\diag(1,T^d,T^{2d+1},T^{3d+1})\).
For the reference \(1\boxplus1\boxplus1\boxplus1\), take a
\(\psi_F\)-Whittaker seed fixed by \(\mathsf K_1\) and of value one at 1.
For example, in the unramified principal series, the section
supported on \(B_{\rm up}w_0 \mathsf K_1\) with value one at \(w_0\) has
Jacquet integral \(\vol(N_4\cap \mathsf K_1)>0\) at 1, since
\(N_4\cap B_{\rm low}\mathsf K_1=N_4\cap \mathsf K_1\). Normalize that value.
We use \(D_*=\diag(1,T^h,T^{2h},T^{3h})\).
The raw seeds \(w_i\) in the grouped bases have left generic character
\(\psi_h\). Project each by the character with coefficient
\(\widehat A_i\) on \(H=(N_4\cap \mathsf K_\ell)\mathsf K_b\) as in Proposition~\ref{rev-unr-deep}.

At the intermediate depth, retain the middle digit. For \(z'\in \mathsf K_\ell\), factor \(Pz'P^{-1}=u l\)
with \(u,l\in \mathsf K_\ell\) upper unipotent and lower triangular.
Then \(D_A lD_A^{-1}\in1+\frP^a\): in the type chain the
effective valuations of the four scaled basis columns are
\(i(2d+1)\), \(0\le i\le3\), and \(2\ell\ge h\ge a\).
The lower reference factor lies in \(\mathsf K_1\). Consequently
\begin{equation}\label{rev-period-eq-5-3}
w_i(z')=\psi_h\big(\tr(\widehat A_i(z'-I))
                      -\tr(A_i(u-I)(l-I))\big).
\end{equation}
Indeed the ordinary lower exponent is \(\tr(A_i(l-I))\)
and \(\tr(A_i(u-I))\) is the generic upper exponent.
For the reference the lower trace vanishes. The second term in
\eqref{rev-period-eq-5-3} vanishes in the character for odd \(h\); for even \(h\)
it depends on \(A_i\bmod T\) and \((z'-I)/T^\ell\bmod T\).
In particular the projections retain value one at 1, by first using
the formula at \(\mathsf K_b\) and then the left generic law.

Take the common quadratic test vector of
Lemma~\ref{lem:quadratic-companion-projector}. The original
integrals both give \eqref{rev-unr-original}, since the upper-left blocks are \(G\).
The column and determinant arguments there apply with \(C_i\): after
the left quotient the contributing domain has \(g={\varkappa} C_i^{-1}\)
with \({\varkappa}\in \mathsf K_\ell\). Right translation between the two domains
preserves the quotient measure, and both determinants have absolute
value one. Since \(\Phi_A\equiv Y^4\bmod T\) and \(Z\) is a unit,
\(C_* C_A^{-1}\) is a principal field unit and is in \(\mathsf K_1\) even
in the basis \((1,Z)\). The quadratic vector has right
eigenvalue \(\eta(\Phi_*(Z)/\Phi_A(Z))\) on it. For a primitive
leading test this is the scalar action of \(U_K^1\) in its type.
For a scalar-leading test the raw shifted type vector of
Lemma~\ref{lem:quadratic-companion-projector}
has the same value, including the scalar norm twist. This
field element centralizes \(G\) and normalizes
\((N_2\cap \mathsf K_\ell)\mathsf K_b\): conjugation adds a \(K_{\ell+1}\) error
to its upper factor and \(\ell+1\ge b\).
The projector character is exactly \(\psi_h^{-1}(\tr
(G({\varkappa}'-I)))\) on that group, because \(b+\ell>h\). It is preserved,
so the eigenvalue survives the projection.

For each \(t\in H\) in the source projector put
\[
 p_i=U_i^{-1}\diag(I,{\varkappa})U_i,\qquad
 y_i=R_i^{-1}tR_i,\qquad z_i=p_i y_i .
\]
Then \(P_0({\varkappa} C_i^{-1})t=U_i z_i R_i^{-1}\).
The last factor on the quartic gives
\(\vartheta_\pi(g_Z(A))^{-1}\). On the reference its conjugate by
\(D_*P\) is the inverse of \(n_Z I+p_Z T^hJ_4+T^{2h}J_4^2\);
it acts trivially by the central character and right \(\mathsf K_1\) invariance.
The remaining \(z_i\) are congruent modulo \(K_{\ell+1}\), so the
second term of \eqref{rev-period-eq-5-3} gives exactly the same character in both
raw values, including at even \(h\). In the first term expand
\(z_i-I=(p_i-I)+(y_i-I)+(p_i-I)(y_i-I)\).
The first trace equals \(\tr(G({\varkappa}-I))\) by \eqref{rev-period-eq-5-2}.
The second trace equals \(\tr(\widehat A_i(t-I))\)
because \(R_i\) commutes with \(\widehat A_i\). It cancels the
projector character. The product traces have the same
character in both integrals by congruence of \(p_i,y_i\) through
the first digit and \(\widehat A_i\bmod T\); their difference has
depth at least \(2\ell+1>h\). The projected integrals therefore
agree up to the two field values already displayed. The
reference contributes \(\eps_F(\tau_\eta,\psi_h)^4\).
Returning to \(\psi_F\) contributes \(\omega_\pi(T)^{2h}\) in
the quotient; \(g_Z(A)=T^{2h}g_C(\beta)\) and
\(\Phi_A(Z)/Z^4=f_\beta(C)/C^4\). This proves \eqref{rev-period-eq-5-1}.

Over \(K\) apply Lemma~\ref{lem:quadratic-high-scalar-gj}
twice to the interior type of Swan \(2a-1<2h\), with
\(\eta,\eta^\sigma\). Its two complete middle factors are retained
in \(\eps_K(\eta,\psi_K)^4=\eps_F(\tau_\eta,\psi_F)^4\).
The norm and trace terms give the right side of \eqref{rev-period-eq-5-1} with
\(\lambda_0\). Finally \(g_C(\beta)/(CC^\sigma)\in U_{D_0}^1\)
and \(CC^\sigma\in F^\times\). Proposition~\ref{rev-period-extraction}
identifies the two field values on this element. Thus every
unramified quadratic comparison is proved for the primitive
half-integral restricted-label pair, and for the independently
specified pair with its common coefficient and scalar attachment.
\end{proof}

\subsubsection{Lower ramified tests}
\label{rev-period-calc-6}

\begin{proposition}[A lower ramified quadratic test of a primitive source]\label{rev-period-prop-6}
For the primitive period-two pair, let \(\tau\) be a scalar-minimal
ramified quadratic test of Swan conductor \(2t-1<r=2a-1\).
Write \(E_\tau\), \(\beta_\tau=T^{-t}X_\tau\), and
\(\vartheta_\tau\) for its type field, ordinary coefficient,
and full field character. Then
\begin{equation}\label{rev-period-eq-6-1}
\eps_F(z,\pi\times\tau,\psi_F)=
   \vartheta_\pi(g_\tau(\beta))^{-1}
   \vartheta_\tau(f_\beta(\beta_\tau))^{-1}q^{4r(1/2-z)},
 \qquad g_\tau(Y)=N_{E_\tau/F}(Y+\beta_\tau).
\end{equation}
\end{proposition}
\begin{proof}
Keep the primitive source of \S\ref{rev-period-calc-4}. Let the test have scalar-minimal
Swan \(r_\tau=2t-1<r=2a-1\), \(\beta_\tau=T^{-t}X_\tau\),
and field label \(\vartheta_\tau\) as in \S\ref{rev-unr-section}. Then the
quartic analytic factor is the expression stated above.
Here \(f_\beta\) is as in \S\ref{rev-period-calc-4}. To verify the change of test in
that proof, put \(d=a-t\ge1,\ A=T^d X_\tau\),
\(Y'=g_A(X)/T,\ B=T^{-2}\Phi_X(A)\). The trace and norm coefficients
of \(g_A\) have depths at least \(d+1,2d+1\).
Thus the integral basis, field support, exact column of volume one,
and identities \eqref{rev-unr-polynomial}--\eqref{rev-unr-block-trace} in the proof of \eqref{rev-period-eq-4-2} all apply.

For the test use its type seed in \((1,X_\tau)\) with character
\(\psi_t^{-1}\), conjugated by \(Q=\diag(1,T^d)\).
On \(1+Z,\ Z\in\frP_2^a\), the same upper elimination as
in \S\ref{rev-period-calc-4} leaves diagonal entries in \(1+T^{\lceil a/2\rceil}\) and
lower entry in \(T^{d+\lfloor a/2\rfloor}\). The diagonal correction
is \(Z_{12}Z_{21}/(1+Z_{22})\), of depth at least \(a\).
Thus the lower factor is in \(1+\frP_2^t\) with its ordinary trace character. The upper denominator correction is again
invisible since \(b+l=a+1\). Together the phases are precisely
\(\psi_a(-\tr(M_A Z))\). On the dual integral the
test field unit \(B\) acts by its value \(\vartheta_\tau(B)\)
in the type. Both determinants have absolute value one.
The change of additive character cancels the central powers in
\(Y'=T^{2a-1}g_\tau(\beta)\) and
\(B=T^{4a-2}f_\beta(\beta_\tau)\), proving \eqref{rev-period-eq-6-1}.

There is a comparison in the strict range \(2r_\tau<r\).
In this range \(u=g_\tau(\beta)/\beta^2\in U_{D_0}^a\):
the two error terms are \(\Tr(\beta_\tau)/\beta\)
and \(N(\beta_\tau)/\beta^2\), with \(D_0\)-valuations at least
\(r-2t+2\) and \(2(r-r_\tau)\). In the ordinary trace of
\(\beta(u-1)\), the first term is an \(F\)-scalar of quartic
trace zero and the second has positive valuation. Hence
\(\vartheta_\pi(u)=1\). In \(E_\tau\) the unit
\(f_\beta(\beta_\tau)/N_{D_0/F}\beta\) differs from 1 by an element
of valuation at least \(r-r_\tau>r_\tau\), by the valuations of
the roots with multiplicity. Its test value is one. Formula \eqref{rev-period-eq-6-1}
therefore becomes
\begin{equation}\label{rev-period-eq-6-2}
\eps_F(z,\pi,\psi_F)^2\,
                             \omega_\tau(N_{D_0/F}\beta)^{-1}.
\end{equation}
The equality uses the one-coset untwisted GJ formula in \S\ref{rev-period-calc-4}; its
additive phase squares to one. The test determinant \(\omega_\tau\)
has integral Swan \(m\le\lfloor r_\tau/2\rfloor<r/4\).
For an ordinary coefficient \(c\) of this scalar,
\((\beta+c)/\beta=1+c/\beta\in U_{D_0}^a\). Its ordinary exponent is \(\Tr_{D_0/F}(c)=4c=0\), so its source value is one, and
\(N(\beta+c)/N\beta\) has \(F\)-depth at least \(r/2-m>m\).
The lower scalar GJ formula identifies \eqref{rev-period-eq-6-2} with
\(\eps_F(z,\pi,\psi_F)\eps_F(z,\pi\omega_\tau,\psi_F)\).

On the Weil side apply strict determinant stability with dominant
representation \(\Sigma\) of break \(r/2\) and virtual twist
\(\rho_\tau-(1\oplus\omega_\tau)\), of rank zero, determinant one
and break at most \(r_\tau/2<r/4\). This gives the same two scalar
factors under the scalar attachment in \S\ref{rev-period-calc-4}. It also proves the
comparison for the explicit restricted-label pair. Proposition~\ref{prop:local-quadratic-fourier-pair} evaluates
the corresponding rank-two arithmetic factor,
retaining both field values. No ramified type field is used as a Weil
inducing field in this reduction.
\end{proof}

\subsubsection{Ramified tests at or above the source break}
\label{rev-period-calc-7}

\begin{proposition}[A ramified quadratic test at or above the primitive break]\label{rev-period-prop-7}
For the primitive period-two pair and a scalar-minimal ramified
quadratic test of Swan conductor \(2t-1\ge2a-1\), the quartic pair
factor is the resultant expression \eqref{rev-period-resultant-factor}.
\end{proposition}
\begin{proof}
Put \(d=t-a\ge0\),
\(A=T^d X,\ Z=X_\tau,\ Y=g_Z(A)/T,\ B=\Phi_A(Z)/T^2\).
Here \(g_Z(W)=W^2+pW+n\) is the quadratic polynomial of \(Z\), and
\(\Phi_A\) the quartic polynomial of \(A\). The elements \(Y,B\)
are units. For \(d>0\), \(Y\) reduces to \(\overline{n/T}\). For \(d=0\), it reduces to \(y+u\ne0\).
The unit assertion for \(B\) follows by taking the common resultant
(the norm of \(Y\) equals the norm of \(B\)).

We use the grouped basis \((1,A,Y,AY)\) and declare its auxiliary
chain weights to be \((0,1,0,1)\). In scaled powers
\((1,A,A^2/T,A^3/T)\), the upper change \(P\) to the grouped basis
has only the off-diagonal entries \(n/T,p/T,n/T,p\) in positions
\(13,23,24,34\). It and its inverse preserve the chain. Multiplication
by \(A\) in scaled powers sends the chain forward at least one
step: this holds on its first three columns by inspection and on
the last by the coefficient bounds
\(v_F([W^{4-i}]\Phi_A)\ge\lceil i(2d+1)/2\rceil\).
Write \(A^\circ\) for the grouped matrix, \(\frP\) for this
auxiliary radical and \(H_4=1+\frP^t\). The function
\(\alpha({\varkappa})=\psi_t(\tr(A^\circ({\varkappa}-I)))\) is a
character on the whole of \(H_4\): the product term is in
\(\frP^{2t+1}\), whose trace is in \(T^{t+1}\OO_F\).

In the type basis \((1,X,X^2/T,X^3/T)\), take the type
Whittaker seed, and transport it by \(D P\),
\(D=\diag(1,T^d,T^{2d},T^{3d})\).
It has left generic character \(\psi_t(n_{12}+T n_{23}+n_{34})\).
Its value on \(H_4\) is \(\alpha\). Indeed factor \(P {\varkappa}P^{-1}\)
as upper unipotent times lower triangular, both in \(1+\frP^t\).
Elimination in this order is valid also at \(t=1\): all trailing
principal minors are units since the reduction of the radical is
strictly triangular in the order by chain weights. The lower factor
after \(D\)-conjugation belongs to the \(1+\frP^a\).
Its ordinary trace pulls back to the trace against the scaled
power matrix for \(\psi_t\), since \(T^a\beta=X\) and
\(T^t\beta=T^dX\). Add the upper generic trace before conjugation
by \(D\). In that auxiliary chain both increments have grade at
least \(t\), so their product paired with the scaled matrix has
grade at least \(2t+1\). This gives exactly \(\alpha({\varkappa})\). Probability projection
onto \((H_4,\alpha)\) therefore keeps value one and gives this right
eigenlaw globally. The matrix \(R=M_Y\) preserves the auxiliary
chain with integral inverse: its expression is
\((n/T)I+(p/T)A^\circ+(A^\circ)^2/T\) and its determinant is a unit.
It commutes with \(A^\circ\), so the projection preserves the right field value \(\vartheta_\pi(Y)\).

Each two-by-two block of \(\frP^t\) is \(\frP_2^t\).
We use the quadratic seed supported on \(N_2 E_\tau^\times H_2\),
\(H_2=1+\frP_2^t\). The grouped block identities \eqref{rev-unr-polynomial}--\eqref{rev-unr-block-trace}
hold with \(G=M_Z,\ C=M_B,\ U=P_0(C^{-1})R\). In particular \(U\)
preserves the auxiliary chain and is upper with weighted generic value
one. Set \(l=\lceil t/2\rceil,\ j=\lfloor t/2\rfloor,\ b=j+1\).
In the original integral, compare right upper-block elements
\(n_+(L)\), \(L\in\frP_2^t\), with their left conjugates.
This gives \(e_2g-e_2\in(T^j,T^l)\), using
\(Le_1\in(T^l,T^j)\) and the middle-root weight \(T\).
On the test support the row of multiplication by
\(e_0+e_1'Z\) is \((e_1',e_0+p e_1')\). Hence the support after
the left quotient is \(H_2\), where the two ordinary traces cancel.

In the dual integral the first-row lower block cuts the column
exactly to \(T^b\OO_F\oplus T^l\OO_F\), as in \S\ref{rev-period-calc-4},
of self-dual volume one. At zero column, arbitrary lower blocks give
\(g^{-1}e_1-C e_1\in(T^l,T^j)=\pp_{E_\tau}^t\)
in the basis \((1,Z)\), by pairing with \(T e_2 L\). On the test
support this gives precisely \(g={\varkappa} C^{-1}\) after the left quotient,
\({\varkappa}\in H_2\). For the converse, \(P_0(g)=
U[U^{-1}\diag(I,{\varkappa})U]R^{-1}\), and the bracket belongs
to \(H_4\). Equation \eqref{rev-unr-block-trace} gives the exact exponent
\(\tr(G({\varkappa}-I))\), canceled by the test. Thus both
quotient integrals have the same positive volume; their quotient
in the grouped chart is
\(\vartheta_\pi(Y)^{-1}\vartheta_\tau(B)^{-1}\).
Equations \eqref{rev-unr-basis-transport}--\eqref{rev-unr-integral-transport} and the additive-character transport cancel
the central powers in \(Y=T^{2t-1}g_\tau(\beta)\) and
\(B=T^{4t-2}f_\beta(\beta_\tau)\). They give \eqref{rev-period-resultant-factor} with
\(\vartheta_\pi\), including its spectral power.
Proposition~\ref{rev-period-extraction} identifies the interior label with the upper label. We apply Proposition~\ref{rev-period-resultant}.
\end{proof}

\subsubsection{Dominant scalar twists of ramified tests}
\label{rev-period-calc-8}

\begin{proposition}[Scalar twists of a ramified test at primitive minimum]\label{rev-period-prop-8}
For the primitive period-two pair the Rankin--Selberg and Weil factors
agree for every scalar twist of a scalar-minimal ramified quadratic
test.
\end{proposition}
\begin{proof}
Write a nonminimal ramified test as \(\tau=\tau_0\otimes(\chi\circ\det)\),
where the minimal ramified \(\tau_0\) has Swan \(2t_0-1\), and put
\(h=\Sw\chi\). If \(h<a\), transfer the twist to the
source. Its shift \(T^a C_\chi\) in \(X\) is in \(T\OO_F\),
and the quartic and rank-two labels acquire the same norm character.
The ordinary determinant error vanishes on the primitive type,
as in \S\ref{rev-period-calc-4}. Use
Proposition~\ref{rev-period-prop-6} for \(t_0<a\) and
Proposition~\ref{rev-period-prop-7} for \(t_0\ge a\).
If \(h<t_0\), the test itself remains scalar-minimal of odd Swan. It remains to treat
\(h\ge\max(a,t_0)\), including the adjacent integer \(h=t_0\).

Set \(C=\beta_{\tau_0}+C_\chi,\ Z=T^h C\).
We use \(g_C(Y)=N_{E_\tau/F}(Y+C)\) and the twisted field label
\(\lambda_c=\lambda_{\tau_0}(\chi\circ N_{E_\tau/F})\). Then
\begin{equation}\label{rev-period-eq-8-1}
\frac{\eps_F(z,\pi\times\tau,\psi_F)}
      {\eps_F(z,\tau,\psi_F)^4}=
 \vartheta_\pi(g_C(\beta))^{-1}\,
             \lambda_c(f_\beta(C)/C^4)^{-1}.
\end{equation}
Indeed \S\ref{rev-period-calc-5} applies with the integral companion \(G=M_Z\) and the
ramified test vector of Lemma~\ref{lem:quadratic-companion-projector}.
Its determinant
argument uses no support assumption. The only extra field action
is on \(Z^4/\Phi_{T^h\beta}(Z)\). This is in \(1+T\OO_F[Z]\),
so it is principal even in the possibly nonmaximal test lattice.
The raw twisted type vector has its eigenvalue \(\lambda_c\)
there. The field unit centralizes \(G\) and preserves the projector
character and group, as in \S\ref{rev-period-calc-5}. All other phase, support and Haar
calculations are identical. This proves \eqref{rev-period-eq-8-1}.

For the equal-rank integral over \(K\), apply
Lemma~\ref{lem:native-quadratic-high-scalar} to the interior type and the lifted test. The unramified test-lift correction
is trivial on this unit, and its norm gives \(f_\beta(C)/C^4\).
Unramified quadratic induction gives
\(\eps_K(\mathrm{BC}_K\tau)^2=\eps_F(\tau)^4\).
Finally \(g_C(\beta)/N_{E_\tau/F}(C)\in U_{D_0}^1\), so scalar
attachment identifies the source field values as in \S\ref{rev-period-calc-4}.
This proves \eqref{rev-period-eq-8-1} arithmetically. Sections~\ref{rev-period-calc-4}--\ref{rev-period-calc-8} give all quadratic
tests for the primitive period-two pair with its restricted field label. The identity \(g_C(\beta)/N_{E_\tau/F}(C)\in U_{D_0}^1\)
uses only the scalar and principal restrictions. The full field
label, including its residue character, is supplied independently
by Proposition~\ref{rev-period-extraction}.
\end{proof}

\subsection{Ramified quadratic tests at integral minimum}

\subsubsection{Tests below the source break}
\label{rev-period-calc-9}

For the period-two pair of Definition~\ref{def:integral-quartic-pairs}(2),
write its interior representation as \(\Pi=\Pi_0\xi\), with
\(r_0=\Sw\Pi_0\) and \(\Sw\xi=m>r_0/2\).
Let \(\beta_0,\lambda_0\) be the ordinary coefficient and full field
character of \(\Pi_0\), and let \(C_\xi\) be an ordinary coefficient
of \(\xi\). On the ramified quadratic type field \(D/K\), put
\[
 H=\beta_0+C_\xi,\qquad
 \lambda_\Pi=\lambda_0(\xi\circ N_{D/K}),\qquad
 f_H(Y)=N_{D/F}(Y+H).
\]
For a ramified quadratic test with field \(E_\tau\), ordinary
coefficient \(\beta_\tau\), and full field character
\(\vartheta_\tau\), put
\(g_\tau(Y)=N_{E_\tau/F}(Y+\beta_\tau)\).

\begin{proposition}[A ramified test below an integral minimum]\label{rev-period-prop-9}
If the quadratic test is scalar-minimal with Swan conductor
\(r_\tau<2m\), the interior pair factor satisfies
\begin{equation}\label{rev-period-eq-9-1}
\frac{\eps_K(z,\Pi\times\mathrm{BC}_K\tau,\psi_K)}
      {\eps_K(z,\Pi,\psi_K)^2}
   =
 \frac{\lambda_\Pi(H)^2}
 {\lambda_\Pi(g_\tau(H))\vartheta_\tau(f_H(\beta_\tau))}.
\end{equation}
\end{proposition}
\begin{proof}
For a scalar-minimal ramified test \(r_\tau=2t-1<2m\), use
Lemma~\ref{lem:native-quadratic-high-scalar} over \(K\) with
the two quadratic inputs interchanged. Take \(\mathrm{BC}_K\tau\)
as the first type and \(\Pi_0\xi\) as the twisted second type,
since \(m\ge\max(t,(r_0+1)/2)\). Put \(A=T^mH\) and
\(X=T^m\beta_\tau\). Even for \(m=t\) we have
\(v_{E_\tau}(X)=2(m-t)+1\ge1\), whereas \(A\) is a unit of
scalar residue over \(K\). Thus the two scaled traces vanish
modulo \(T\) and the norm difference is a unit, as required
also in the even middle sum of that lemma.
The lifted argument \(N_{D/K}(\beta_\tau+H)\) has
\(E_\tau K\)-valuation \(-4m\), so its unramified sign is one.
Its norm to \(E_\tau\) is \(f_H(\beta_\tau)\).

For the second argument we have
\[
 \frac{g_\tau(H)}{H^2}
     =1+(\Tr_{E_\tau/F}X)A^{-1}+N_{E_\tau/F}(X)A^{-2}
     \in 1+T\OO_F[A],
\]
since \(A\) has unit constant term in its multiplication polynomial.
On this group Lemma~\ref{lem:integral-period-two-companion-vector}
retains \(\lambda_\Pi\) on the projected quartic vector.
Indeed the multiplier centralizes \(A\) and is the identity modulo
\(T\) in the power order, so conjugating the upper projector at
level \(\lceil m/2\rceil\) adds only an ordinary increment,
with the trace unchanged. The argument occurs inversely, giving
the quotient \(\lambda_\Pi(H)^2/\lambda_\Pi(g_\tau(H))\).
Propositions~\ref{prop:ramified-quadratic-analytic-factor}
and~\ref{prop:period-two-gj-descent} now give the same expression
on the quartic side after division by \(\eps_F(z,\pi,\psi_F)^2\).
\end{proof}

\subsubsection{Tests above the source break}
\label{rev-period-calc-10}

\begin{proposition}[Ramified tests at an integral minimum]\label{rev-period-prop-10}
Let the interior representation of the period-two pair in
Definition~\ref{def:integral-quartic-pairs}(2) have positive integral break
\(m\). The quartic factor comparison holds for scalar-minimal ramified
quadratic tests of Swan conductor greater than \(2m\) and for every
ramified quadratic test that is not scalar-minimal.
\end{proposition}
\begin{proof}
To construct the type vector for an aligned integral period-two datum, write
\(b_0=(r_0+1)/2\), \(D=m-b_0\ge0\), \(X=T^{b_0}\beta_0\),
\(s=T^m C_\xi\), \(Z=T^m H=s+T^D X\). Here \(X\) is a uniformizer
of the ramified quadratic field \(D_0/K\), and \(\bar s\in k_2\setminus k\).
We use the following aligned period-two lattice chain
of the ideals of \(D_0\) in \(\End_F(D_0)\), with order
\(\mathfrak A\), radical \(P\), and \(P_B^i=P^i\cap\End_K(D_0)\).
On \(D_0^\times(1+P_B^{b_0})\) take the rank-two character type
\(\Lambda_\Pi=\Lambda_0(\xi\circ\det_K)\). Its field label is
\(\lambda_\Pi\). The formulas below also apply to an existing quartic type with this defining sequence and these simple-character restrictions. The central characters are to agree.

The finite local order \(R=\OO_F[Z]\) contains \(\OO_K\).
Indeed its residue field is \(k_2\), and it is Henselian, so the simple
roots of \(x^{q^2}-x\) lift to the unique constant representatives in
\(D_0\). Thus \(R=\OO_K+T^D\OO_K X\) and \(F[H]=D_0\).
Let \(g_s\) be the quadratic polynomial of \(s\), \(p_s=\Tr_{K/F}s\).
Then \(Y=g_s(Z)/T^D=X(p_s+T^D X)\) is a uniformizer, including at
\(D=0\). The basis \((1,Z,Y,ZY)\) is integral, with chain weights
\((0,0,1,1)\). It differs from \((1,s,Y,sY)\) by a matrix in
\(1+P^{2D+1}\): the changed columns are \(T^D X\) and \(T^D XY\).
The grouped basis of \(R\) is \((1,Z,T^D Y,T^D ZY)\).

The simple-character recursion here has top exponent \(2m\)
and lower exponent \(2b_0-1\). In each lattice power split the endomorphisms
into the \(K\)-linear and \(\sigma\)-semilinear summands. These are integral
projections since \(K/F\) is unramified and \(s-s^\sigma\) is a unit.
On the second summand \(\operatorname{ad}s\) is invertible in every grade;
the lower perturbation \(T^m\beta_0\) raises the grade by \(2D+1\).
On the linear summand the commutator is that of the minimal ramified
quadratic stratum for \(\beta_0\): on grade zero a pair of scalar actions
on the two successive \(k_2\)-lines commutes with its uniformizer exactly
when the two scalars agree. Applying the defining-sequence recursion to the two summands, the simple character on
\[
 H^1=U_{D_0}^1(1+P_B^{b_0})(1+P^{m+1})
\]
uses \(\Lambda_\Pi\) on the first two factors and
\(1+V\mapsto\psi_F(\tr(HV))\) on the last. The restrictions
agree on \(1+P_B^{m+1}\), since its quadratic determinant term has
\(K\)-depth at least \(m+1\) and its trace is ordinary for \(\xi\).

On the intersection with the field this is the specified field character.
The odd lower exponent gives the same linear factor in
\(J^1=U_{D_0}^1(1+P_B^{b_0})(1+P^m)\); put \(J=D_0^\times J^1\).
The only Heisenberg quotient is the semilinear summand in degree \(m\).
Its commutator form is nondegenerate by the trace pairing of the two
graded components in total degree \(2m\) and the invertibility of
\(\operatorname{ad}s\) there. We use the Heisenberg representation
and an extended maximal simple type containing it. All choices of extension
retain the specified action of \(H^1\). A tame or unramified character of
\(D_0^\times\) can adjust the extension's central character: a character
on \(k^\times\) extends to \(k_2^\times\), and its value on \(T\) is
adjusted by an unramified square root. This choice does not change \(H^1\).

Let \(N\) be upper unipotent in the type basis \((1,Z,Y,ZY)\). There
\(H\) is Hessenberg and \(\psi_N(n)=\psi_F(\tr(H(n-I)))\)
is a generic character with simple-root coefficients
\(T^{-m}(1,T^D,1)\).
More generally an element in \(N\cap J\) fixes 1; writing it as
\(M_e(1+V)\) with \(V\in P^{b_0}\) gives
\(e^{-1}-1=V(1)\in\pp_{D_0}^{b_0}\). Thus its field factor
is absorbed in \(1+P_B^{b_0}\). For \(n=I+U\in N\cap H^1\), write
\(U=U_B+U_s\) in the linear and semilinear summands. Then
\(U_B\in P_B^{b_0}\), \(U_s\in P^{m+1}\). Factor off \(I+U_B\) on the
left. The remaining increment is semilinear and its trace against \(H\)
is zero, as is the trace of \(HU_s\).

Conjugate \(U\) to a strictly upper matrix for \((1,s,Y,sY)\). The
change is in \(P^{b_0+2D+1}\subset P^{m+1}\). In the basis $(1,s,Y,sY)$
the two diagonal blocks are multiples of the rank-one matrix \(E_{12}\),
whose semilinear projection over the residue field is nonzero: a nonzero
linear map on a one-dimensional \(k_2\)-space has \(k\)-rank two.
Thus the coefficients of these blocks have valuation at least
\(\lceil(m+1)/2\rceil\), since the semilinear component has depth
\(m+1\). The lower-left block is zero. Returning to \(U_B\), both
diagonal \(K\)-entries still have that bound, while its lower-left and
upper-right entries have bounds \(\lceil(b_0+2D)/2\rceil\) and
\(\lceil(b_0+1)/2\rceil\). Their sum is \(m+1\). Consequently
\(\det_K U_B\in T^{m+1}\OO_K\), and \(\tr_K U_B\)
is ordinary for \(\xi\). The determinant character on \(I+U_B\) now
has exactly the trace exponent \(C_\xi\tr_K U_B\).
Together with the \(\beta_0\)-ordinary law this proves agreement
with \(\psi_N\) on \(N\cap H^1\).

The image of \(N\cap J\subset J^1\) in \(J^1/H^1\) is isotropic,
since \(\psi_N\) kills its commutators. Every extending weight on this
subgroup occurs in the Heisenberg representation: the characters of an
isotropic subgroup are permuted transitively by the nondegenerate
commutator pairing. Choose a weight functional for \(\psi_N\) and a
vector pairing to 1; extend their type coefficient on \(J\) by left
\(\psi_N\)-equivariance on \(NJ\) and zero outside. This produces the
Whittaker seed, with its scalar right actions on \(H^1\) and the
centre. Thus the seed restricts on \(F^\times U_{D_0}^1\) to the type character.

Transport this seed to the cyclic power basis of \(R\). The upper
unitriangular integral change grouping the powers by \(g_s\) and the
diagonal change \(\diag(1,1,T^D,T^D)\) give left simple
character \(\psi_m\). Put \(b=\lfloor m/2\rfloor+1\). On \(\mathsf K_b(R)\)
factor in the grouped coordinates as upper unipotent times lower
triangular, both congruent to the identity modulo \(T^b\). After the
diagonal change the lower factor belongs to \(1+P^{m+1}\): the two
type weight blocks are nondecreasing, the lower off-diagonal block
gains \(2D+1\), and \(2b\ge m+1\). The upper generic and lower ordinary
traces add to \(\psi_m(\tr(M_Z({\varkappa}-I)))\), since their
product error in cyclic coordinates has depth \(2b>m\). Probability
projection onto this character of \(\mathsf K_b(R)\) keeps the value 1 and
gives the global right ordinary law. Every field unit in
\(F^\times U_{D_0}^1\cap R^\times\) already acts by its character,
normalizes \(\mathsf K_b(R)\), and preserves its character since it commutes
with \(Z\). This action survives the projection.

For a higher scalar-minimal ramified test \(t>m\), use \S\ref{rev-period-calc-7} with
\(d=t-m\), \(A=T^d Z\), and its quadratic test polynomial \(W^2+pW+n\).
The quartic field factor is
\[
 Y=g_{X_\tau}(A)/T=n/T+pT^{d-1}Z+T^{2d-1}Z^2
       \in (n/T)(1+TR).
\]
In the scaled powers the diagonal weights are
\((0,d,2d-1,3d-1)\). Factoring the auxiliary \(1+P_{\rm aux}^t\)
in upper/lower order as in \S\ref{rev-period-calc-7} puts its lower factor in \(\mathsf K_b(R)\):
the diagonals have depth \(\lceil t/2\rceil\ge b\); where the
affine entry bound loses one, the scaling gains at least \(d\), and
the sole adjacent step gaining \(d-1\) has no loss. The auxiliary
trace product error is invisible as in \S\ref{rev-period-calc-7}, since multiplication by
\(A\) sends the auxiliary chain forward one step. The value at \(Y\) survives its second projection because \(Y\) preserves
the chain and commutes with the coefficient.
More explicitly, use the alternating chain and the two row and
column pairings in the proof of
Proposition~\ref{rev-unr-remaining-minimal}, with \(a=t\) there.
Here the input is the cyclic ordinary vector on \(\mathsf K_b(R)\)
just constructed, and \(Y\) in this higher-test calculation is
the unit \(g_{X_\tau}(A)/T\). The argument uses only this
ordinary law, the upper character and the scalar at the indicated
unit. The direct integral is the nonzero quotient volume of the
quadratic ordinary group. The dual integral has that same volume,
the column of volume one and the two inverse unit values.

The original, column,
unit-pivot and dual integrals of \S\ref{rev-period-calc-7} therefore apply with this seed.
They give the inverse field factors at \(g_\tau(H)\) and
\(f_H(\beta_\tau)\), and \(q^{4r_\tau(1/2-z)}\). On the lower-rank
side transfer \(\xi\) from \(\Pi_0\) to \(\mathrm{BC}_K\tau\);
since \(m<t\) this test remains odd-minimal and its coefficient is
\(\beta_\tau+C_\xi\). Lemma~\ref{lem:native-quadratic-resultant}
applies since \(2t-1>2m>r_0\). It yields the
same two polynomials: the norm twist of its test label gives precisely
\((\xi\circ N_{D_0/K})(g_\tau(H))\). The lifted sign is one at this even valuation.

For nonminimal tests write \(\tau=\tau_0\chi\) as in \S\ref{rev-period-calc-8} and
\(h=\Sw\chi\). If \(h<t_0\) the test is still odd-minimal.
If \(h\le m\), transfer the twist to the source: the residue generator
\(s\) changes by an \(F\)-scalar, remains nonrational, and the two
labels acquire the same norm twist. In the remaining range
\(h>m,\ h\ge t_0\), put \(C=\beta_{\tau_0}+C_\chi\). For this integral
scalar-dominant test use the comparison with the spherical reference
in \S\ref{rev-period-calc-5} and \S\ref{rev-period-calc-8}. In the source power basis the additional diagonal
weights are \((0,h-m,2(h-m),3(h-m))\). A lower factor of depth
\(\lceil h/2\rceil\ge b\) lies in the cyclic ordinary group
after weighting. The two companion matrices agree modulo \(T\);
therefore the even middle correction, both projectors, column,
determinant and Haar terms match exactly as in \eqref{rev-period-eq-5-2}--\eqref{rev-period-eq-5-3}.
The source field matrix \(g_{T^h C}(T^h H)\) is a scalar unit
times \(1+TR\). The ratio to \(\eps_F(\tau)^4\) is
\(\lambda_\Pi(g_C(H))^{-1}\lambda_c(f_H(C)/C^4)^{-1}\) for the
aligned pair, with the source field action replaced by its specified
quartic label for independent data.

For the rank-two verification move \(\xi\) to the lifted test.
Write \(\chi_K=\chi\circ N_{K/F}\), \(L=E_\tau K\),
\(N=N_{L/K}\), \(B=C+C_\xi\), and let \(\lambda_{c,K}\)
be the lifted test label including the twist by \(\chi_K\).
Apply Lemma~\ref{lem:native-quadratic-high-scalar} to
\(\Pi_0\) and the lifted minimal test with scalar
\(\chi_K\xi\), since \(h\ge\max(b_0,t_0)\).
Its denominator uses the twisted test. To return to the original
denominator multiply by the square of
\[
 \frac{\eps_K(\mathrm{BC}_K(\tau)\xi)}
      {\eps_K(\mathrm{BC}_K\tau)}
 =\lambda_{c,K}(B/C)^{-1}\xi(NB)^{-1}.
\]
Indeed in Lemma~\ref{lem:quadratic-high-scalar-gj} over \(K\)
use the two scalar coefficients \(c=C_\chi\) and \(c'=c+C_\xi\).
They have the same leading digit and are ordinary on
\(U_K^{\lfloor h/2\rfloor+1}\). In the squared Tate factors
the additive constants square to one. At even \(h\) the two
middle sums agree term by term because \(\xi\) is ordinary
already on \(U_K^{h/2}\), as \(m<h\). At odd \(h\) there
is no middle sum. The quotient of squared Tate factors is thus
\(\chi_K(c'/c)^{-2}\xi(c')^{-2}\), cancelling exactly the
coefficient powers in the two norm denominators. This proves
the displayed identity, including \(h=t_0\).

Put \(Q=N_{D_0/K}(\beta_0+B)\), taking this norm after scalar
extension to \(L\). The two test-field arguments combine as
\((Q/B^2)(B/C)^2=Q/C^2\); the two \(\xi\)-arguments combine as
\(N_{E_\tau K/K}(Q/B^2)N_{E_\tau K/K}(B)^2=N_{D_0/K}(g_C(H))\).
The last equality is the norm of the same resultant in the two orders. The unramified sign in \eqref{eq:quadratic-unramified-type-label} is trivial on the ratio unit.
Interior lifting gives equality on \(U_D^1\), and the central scalar agrees by the determinant. Thus all the field values used here are those of the named pair. Corollary~\ref{cor:unramified-quadratic-exhaustion} already supplies every unramified quadratic test for the same pairs by Definition~\ref{def:integral-quartic-pairs}(2).
\end{proof}

\section{Period-two types with rational leading residue}\runningguide{Part \thepart\quad\S\thesection\qquad Period-two types with rational leading residue}
\label{sec:period-rational-leading}

At half-integral minimum the leading residue of the ordinary
coefficient can lie in the ground residue field. A ramified quadratic
coefficient then approximates the quartic coefficient. For a repeated
coefficient the residual cuspidal type enters the integral. At positive
derived Swan the comparison also depends on the first grade at which the
source or the test differs from its quadratic approximation. The proof of
Theorem~\ref{rev-period-complete} at the end of the section collects these
cases with the primitive and integral comparisons.

\subsection{Repeated coefficients and the derived character}

\subsubsection{The repeated coefficient and its finite cuspidal type}
\label{rev-period-calc-11}

\begin{proposition}[Repeated coefficients with cuspidal residue type]\label{rev-period-prop-11}
Suppose the common ordinary coefficient is repeated over \(F\), the
quartic residual type is cuspidal, and the interior characters are
those of Proposition~\ref{rev-period-extraction}. The quartic pair
comparison holds for quadratic tests of unequal break, for
equal-break tests of different leading residue, and for tests
with the common ordinary coefficient and tame residual character.
\end{proposition}
\begin{proof}
For the repeated quadratic stratum with a cuspidal residue type,
suppose \(P=P^\sigma\), and let \(E=F[X]\) be ramified quadratic,
\(X^2+pX+n=0\), \(v_F(n)=1\), and \(p\in T\OO_F\).
Thus \(D_0=EK\), and \(n/T\) reduces to the given scalar
\(y\in k^\times\). On the \(E\)-space
\(D_0=E\oplus\omega E\), put
\[
 B=M_2(E),\quad H=1+\frP^a,\quad
 J=E^\times\GL_2(\OO_E)H,\quad \beta=T^{-a}X .
\]
Here \(\frP\) is the radical of the period-two lattice chain
and \(\omega\in\OO_K\) has residue outside \(k\).
Let \(\pi=\mathrm{c\!-\!Ind}_J^{\GL_4(F)}\Lambda\).
Assume its type acts on \(H\) by
\(1+Z\mapsto\psi_F(\tr_F(\beta Z))\), and on
\(\GL_2(\OO_E)\) by \(\chi_E\circ\det_E\) times
the inflation of a cuspidal representation \(\sigma_f\) of
\(\GL_2(k)\). The field character on the intersection is
understood to be the one specified by this type.

We record the resulting alignment. For \(z\in\OO_{D_0}^\times\),
the determinant of multiplication on the two \(E\)-lines is
\(N_{D_0/E}z\). Thus \(\Lambda\) acts on \(U_{D_0}^1\) by
\(\chi_E\circ N_{D_0/E}\). On the residue torus its two missing
weights, by Lemma~\ref{rev-period-green}, are
\(\theta(\chi_E\circ N_{k_2/k})\) and its Frobenius conjugate,
where \(\theta\) is the regular character of \(\sigma_f\).
Proposition~\ref{rev-period-extraction} gives these two possibilities
for \(\lambda_0|_{k_2^\times}\) and gives the preceding principal
character on \(U_{D_0}^1\). Both agree with the type scalar
\(\ell_\pi\) on \(k^\times\), and \(\lambda_0(X)=\ell_\pi(X)\)
by the same extraction. Hence \(\lambda_0|_{E^\times}=\ell_\pi\),
including the value on \(c=X+p\). This argument uses only the
unramified extension \(D_0/E\).

Take the \(F\)-basis \((X,1,\omega,\omega X)\) of weights
\((1,0,0,1)\), and define
\[
 \psi^\circ(u)=\psi_a(nu_{12}+u_{34})\,\psi_F(u_{23}),\qquad
 \psi_a(v)=\psi_F(T^{-a}v).
\]
The ordinary coefficient on the two diagonal blocks has multiplication
matrices
\[
 \begin{pmatrix}p&1\\ n&0\end{pmatrix},\qquad
 \begin{pmatrix}0&n\\1&p\end{pmatrix}.
\]
For \(s=s_0+s_1X\in\OO_E\), write
\(n_E(s)=\left(\begin{smallmatrix}1&s\\0&1\end{smallmatrix}\right)\)
in the \(E\)-basis \((1,\omega)\). This is upper unipotent in the
chosen \(F\)-basis and its \(23\)-entry is \(s_0\). Thus the middle
simple root induces the residue character \(s\mapsto\Psi(\bar s)\)
on the unipotent subgroup of \(\GL_2(k)\).

Let \(L_f\) be the finite Whittaker functional for this character.
Then \(L_f\Lambda(u)=\psi^\circ(u)L_f\) for all \(u\in N_4\cap J\).
Indeed a determinant-unit element of \(J\) lies in
\(\GL_2(\OO_E)H\). If \(u=bh\in N_4\cap J\),
its \(E\)-linear approximation \(b\) agrees with \(u\) modulo
\(\frP^a\). The lower \(E\)-block of \(b\) is zero modulo
\(\pp_E^a\). Each diagonal \(E\)-multiplier \(c_0+c_1X\)
is \(1\bmod\pp_E^a\). To check this, put
\(j=\lfloor a/2\rfloor,\ l=\lceil a/2\rceil\).
In the first, reversed block the lower-left entry is \(nc_1\)
and has depth at least \(j+1\); in the second block the lower-left
entry \(c_1\) has depth at least \(j\). In both blocks the diagonal
entry \(c_0\) is \(1\bmod T^l\). Consequently \(b\equiv
n_E(s)\pmod{\pp_E^a M_2(\OO_E)}\) for some integral
\(s\). This proves
\[
 N_4\cap J=n_E(\OO_E)(N_4\cap H).
\]
On the first factor the determinant is one and the finite functional
has character \(\Psi(\bar s)\). On the second factor the \(23\)-entry
belongs to \(T^l\OO_F\), and the ordinary trace is exactly
the remaining two simple-root terms.

Choose a vector \(v_f\) such that its finite Whittaker function
takes the value \(1_{\bar {\upsilon}=1}\) on
\(\diag(\bar {\upsilon},1)\), \(\bar {\upsilon}\in k^\times\).
One can take a normalized vector of the \(\Psi\)-eigenspace of the
upper unipotent group: diagonal conjugation carries different
nontrivial characters to distinct ones. The restriction of a finite
cuspidal of \(\GL_2(k)\) has all these eigenspaces with
multiplicity one, since its dimension is \(q-1\), its unipotent
invariants vanish, and the diagonal torus is transitive on the
nontrivial characters. Compact induction now gives the Whittaker function
\[
 W(uj_0)=\psi^\circ(u)L_f(\Lambda(j_0)v_f),\qquad j_0\in J,
\]
extended by zero off \(N_4J\), with \(W(1)=1\). Indeed the verified
intersection law gives the Whittaker functional on compact induction
by the sum over \((N_4\cap J)\backslash N_4\) of the translated compact
section against \((\psi^\circ)^{-1}\).

On the mirabolic \(P_4\), which fixes the last row vector, the exact
support and values are
\[
 \begin{aligned}
 \operatorname{supp}(W|_{P_4})
 &=N_4\diag_E(U_E^1,1)(H\cap P_4),\\
 W(u\diag_E({\upsilon},1)h)
 &=\psi^\circ(u)\chi_E({\upsilon})\psi_F(\tr_F(\beta(h-I))).
 \end{aligned}
\]
To see this, let \(l_4=(0,0,0,1)\) and \(u b h\in P_4\) with
\(b\in E^\times\GL_2(\OO_E)\). Since \(l_4 b=l_4h^{-1}\),
the images \(l_4 b(\pp_{D_0}^i)\) equal
\(l_4(\pp_{D_0}^i)\) for every \(i\); hence the lattice
translation by \(b\) is zero. Its lower \(E\)-row is a pair \((c,d)\),
and direct multiplication gives
\[
 l_4 b=(c_0+p c_1,c_1,d_1,d_0+p d_1),\qquad
 l_4\frP^a=(T^l,T^j,T^j,T^l)\OO_F .
\]
Thus \(c\in\pp_E^a\) and \(d-1\in\pp_E^a\).
Modulo \(1+\pp_E^a M_2(\OO_E)\) we can write
\(b=n_E(s)\diag_E({\upsilon},1)\) for a unit \({\upsilon}\).
Absorb \(n_E(s)\) on the left. The finite vector forces
\(\bar {\upsilon}=1\), and on these elements its value is one. Since all the
remaining factors preserve \(l_4\), the new right factor lies in
\(H\cap P_4\). This gives both inclusions and the displayed values.

In particular the extra quotient visible in the original integral
is \(U_E^1/U_E^a\). It is trivial at \(a=1\). At higher \(a\) its
measure and its character value enter the coupling to the
quadratic Whittaker vector. The dual integral uses the
values on the block Weyl cell, where the finite matrix coefficient \(L_f(\sigma_f(\bar b)v_f)\) enters.

For all higher nonscalar tests of this type, obtain a cyclic matrix by
supplying the missing subdiagonal inside the ordinary matrix coset. No separability condition on \(E/F\) is needed. Put
\(c=X+p\), a uniformizer in \(E\), and switch to the \(F\)-basis
\[
 \mathcal B=(b_1,b_2,b_3,b_4)=(1,X,c\omega,Xc\omega).
\]
Its chain weights are \((0,1,1,2)\). The two diagonal blocks of
\(M_X\) are both \(\left(\begin{smallmatrix}0&n\\1&p\end{smallmatrix}\right)\).
The middle entry of \(n_E(s)\) is now the coefficient of \(X\) in
\(s(X+p)\), which is exactly \(s_0\), since \(X(X+p)=n\).
Both diagonal blocks use the power basis \((1,X)\), the three entries
of depth \((l,j,l)\) force each of their field multipliers to be
\(1\bmod\pp_E^a\), and the \(23\)-entry of
\(\frP^a\) still has depth \(l\). Thus the raw
Whittaker function on \(N_4J\) has simple-root character
\(\psi_a(u_{12}+T^a u_{23}+u_{34})\), value one at 1, and the
global ordinary law on \(H\).

Consider the following \(F\)-linear matrix in \(\mathcal B\):
\[
                  S=M_X+T^a E_{32}.
\]
It is lower block triangular with characteristic polynomial \(P^2\).
The auxiliary matrix \(T^{-a}S\) gives exactly the same ordinary
character on \(H\) as \(\beta\), since \(E_{32}\) has chain degree
zero and \(\tr_F(E_{32}\frP^a)\subset T\OO_F\).
It satisfies
\[
 Sb_1=b_2,\qquad Sb_2=nb_1+pb_2+T^a b_3,\qquad Sb_3=b_4 .
\]
Hence \(b_1\) is cyclic and the three simple-root coefficients in
the raw seed are precisely the subdiagonal of \(S\). Only \(M_X\)
is used for the field action.

For an unramified quadratic test in \S\ref{rev-period-calc-5} of depth \(h\ge a\), put
\(d=h-a\), \(A=T^d S\), \(A_0=T^d M_X\). The polynomial of \(A\)
is the polynomial of \(A_0\), with multiplicities. Relative to
\(\mathcal B\) the columns \(1,A,A^2,A^3\), applied to \(b_1\), have
matrix \(D U\), where
\begin{equation}\label{rev-period-unscaled-power-coordinates}
 \begin{gathered}
 D=\diag(1,T^d,T^{2d+a},T^{3d+a}),\\
 (U_{13},U_{14},U_{23},U_{24},U_{34})
 =(T^{2d}n,T^{3d}pn,T^d p,T^{2d}(p^2+n),T^d p).
 \end{gathered}
\end{equation}
All other off-diagonal entries of \(U\) vanish, its diagonal is one,
and \(U\equiv I\bmod T\). In the grouped basis use \(D U P_0\) in
place of \S\ref{rev-period-calc-5} \(D_A P\), writing \(P_0\) for that section's
upper unitriangular grouping matrix. The coefficients of the left
generic character in the power basis become \((1,1,1)\) for
\(\psi_h\). For \(z'\in \mathsf K_\ell\) factor
\(UP_0 z'P_0^{-1}U^{-1}=u l'\) into upper unipotent and lower
triangular terms in \(\mathsf K_\ell\). The type weights of the scaled
columns of \(D\) are
\((0,2d+1,4d+2a+1,6d+2a+2)\), which increase. Since
\(2\ell\ge h\ge a\), the conjugated lower term lies in \(H\).
Write \(A_{\rm cyc}\) for the ordinary power companion and
\(\widetilde A=U A_{\rm cyc}U^{-1}\). Its contribution and the
upper generic character give \eqref{rev-period-eq-5-3}, with cross term
\[
       -\tr(\widetilde A(u-I)(l'-I)).
\]
Here the linear term is still the trace against
\(P_0^{-1}A_{\rm cyc}P_0\). Indeed
\(D^{-1} A D=\widetilde A\), and the source lower trace can use
\(T^{-a}S\) by the ordinary law.

In the even-middle comparison
the two grouped arguments of \S\ref{rev-period-calc-5} agree modulo \(T^{\ell+1}\).
Upper and lower elimination at the identity has first digit given
by the strictly upper and the lower triangular entries, respectively.
Conjugation by \(U\equiv I\bmod T\) does not change those digits, and
\(\widetilde A\bmod T=J_4\bmod T\). Thus the quadratic
cross terms have identical additive values in the two integrals.
For odd \(h\) their depth already exceeds \(h\).

The right polynomial-unit action used in the projection is also exact.
For the test polynomial \(g_Z\) one has \(R_0=g_Z(A_0)\in E^\times\),
with scalar nonzero residue. The matrix \(g_Z(A)-R_0\) is a strictly
lower two-by-two block, in \(\frP^{2a}\); this follows by
expanding the quadratic and using \(A-A_0=T^{a+d}E_{32}\).
Consequently \(R_0^{-1}g_Z(A)\in H\) and its ordinary trace against
the block diagonal \(\beta\) is zero. Thus the action of \(g_Z(A)\)
on the type is that of \(R_0\).

On a scalar-residue unit of
\(E^\times\) this is the scalar of \(\Lambda\). In particular
the projector retains this right eigenvalue. All auxiliary block,
column, Haar and reference computations in \S\ref{rev-period-calc-5} use the power companion \(A_{\rm cyc}\) and apply as written. They give
\eqref{rev-period-eq-5-1} with the original field coefficient \(\beta\) and the
field action of \(\Lambda\). The relevant centred element
belongs to \(F^\times U_E^1\). Accordingly this is already the
comparison with a rank-two type on \(D_0/K\) with the same
ordinary coefficient and the following specified label alignment:
\(\lambda_0\) agrees with the scalar of \(\Lambda\) on
\(F^\times U_E^1\subset E^\times\).
At \(\upsilon\in U_E^1\) the scalar of \(\Lambda\) is
\(\chi_E(\upsilon^2)\); on
\(F^\times\) it is the quartic central character. As in \S\ref{rev-period-calc-5} the
conclusion concerns its stated quadratic test and the central
scalar transfers for which these same type data have been matched.

The same integral calculation covers a ramified test
\(\tau=\tau_0\otimes(\chi\circ\det)\) with
\(\Sw\tau_0=2t_0-1\) minimal and \(h=\Sw\chi\ge\max(a,t_0)\).
Put \(C=\beta_{\tau_0}+C_\chi,\ Z=T^h C\), and use the vector of
Lemma~\ref{lem:quadratic-companion-projector}. The grouped source
calculation just made requires \(Z\) integral of unit norm.
Indeed \(g_Z(A_0)\) has residue \(N_{E_\tau/F}(Z)\) in \(E\),
and \(\Phi_A(W)\equiv W^4\bmod T\). Thus both grouped
companions have invertible test blocks and the same reduction
as in \S\ref{rev-period-calc-5}. Since \(Z\) is a unit even in
\(\OO_F[Z]\), the test quotient \(Z^4/\Phi_A(Z)\) belongs to
\(1+T\OO_F[Z]\), where the projected vector retains the twisted
field label. The even middle comparison uses the same \(U\equiv I\)
modulo \(T\) in \eqref{rev-period-unscaled-power-coordinates}.
This proves \eqref{rev-period-eq-8-1} with source action
\(\ell_\pi\) and \(f_\beta(W)=N_{D_0/F}(W+\beta)\).

For the interior comparison apply
Lemma~\ref{lem:native-quadratic-high-scalar} over \(K\).
The source argument \(g_C(\beta)=T^{-2h}g_Z(A_0)\) belongs to
\(F^\times U_E^1\). With \(f_{\beta,K}(W)=N_{D_0/K}(W+\beta)\)
we have \(f_\beta=f_{\beta,K}^2\), and
\(f_{\beta,K}(C)/C^2\in1+T\OO_F[Z]\). Its norm under the
unramified test lift is \(f_\beta(C)/C^4\), so the lift sign is
trivial on this argument. The remaining test factor is
\(\eps_K(\mathrm{BC}_K\tau)^2=\eps_F(\tau)^4\) as in
\S\ref{rev-period-calc-8}. This gives the comparison also at
\(h=a\) and \(h=t_0\).

For scalar-minimal ramified tests use the scaled powers of \S\ref{rev-period-calc-7}. Let \(t\ge a,\ d=t-a,\ A=T^d S,\ A_0=T^d M_X\), and
\(Z=X_\tau\). Suppose \(d>0\), or \(d=0\) and
\(\overline{Z^2/T}\ne y\). In both cases \(Y_0=g_Z(A_0)/T\)
and the test field element \(\Phi_A(Z)/T^2\) are units; the first
has scalar residue. The last two power columns in \eqref{rev-period-unscaled-power-coordinates}
are divided by \(T\). Writing \(C_{\rm sc}=\diag(1,1,T^{-1},T^{-1})\),
we obtain the matrix \(D'U'\) for \((1,A,A^2/T,A^3/T)b_1\), with
\[
 D'=D C_{\rm sc},\qquad U'=C_{\rm sc}^{-1}U C_{\rm sc}.
\]
The upper \(U'\) and its inverse preserve the auxiliary chain
\((0,1,0,1)\), also at \(d=0\). In particular \(U'_{14},U'_{34}\)
have depth at least one. The type scaled weights minus the
auxiliary weights are \((0,2d,4d+2a-1,6d+2a-1)\), nondecreasing.
Thus the conjugated lower elimination term from the auxiliary
\(\frP_{\rm aux}^t\) lies in the \(\frP^t
\subset\frP^a\), and the upper character is
\(\psi_t(u_{12}+T u_{23}+u_{34})\). The transported companion
raises the auxiliary chain by one; hence the cross term in the
ordinary law has trace in \(T^{t+1}\OO_F\), as in \S\ref{rev-period-calc-7}.

Finally \((g_Z(A)-g_Z(A_0))/T\) is strictly lower block triangular
of depth at least \(2a-1\): \(M_X\) increases chain degree
by one and the trace coefficient of \(Z\) belongs to \(T\OO_F\).
It follows that the right scalar on \(g_Z(A)/T\) equals the
one on \(Y_0\). \S\ref{rev-period-calc-7} two projected integrals now have the same
quotient volume and give \eqref{rev-period-resultant-factor}, using this original field action
and the test field label. The same alignment on
\(F^\times U_E^1\) gives equality with the rank-two arithmetic
factor. At \(t=a,\ \overline{Z^2/T}=y\), the element \(Y_0\)
is no longer a unit and can be zero; these projector and inverse
arguments do not evaluate that test.

For lower tests of the same repeated stratum, put the source at
its own scale, \(A=S\), and take \(Z=T^a\beta_\tau\) in a lower
ramified test, or \(Z=T^a C\) as in a lower unramified test of
\S\ref{rev-period-calc-4}. Then \(p_Z,n_Z\in T\OO_F\) in the quadratic polynomial
of \(Z\), with \(n_Z/T\in T\OO_F\).
We use the \(d=0\) scaled powers, \(Y=g_Z(S)/T\), and the grouped
basis of \S\ref{rev-period-calc-7}. Both the field element \(Y_0=g_Z(M_X)/T\), whose residue is \(y\), and \(B=\Phi_S(Z)/T^2\) are units. Replacing the earlier factor $DU$ by $D'U'$ in the projector computation of \S\ref{rev-period-calc-7} gives the source projection on \(H_4=1+\frP_{\rm aux}^a\) and its right ordinary law. It preserves the scalar action
of \(Y\), equal to that of \(Y_0\). The Whittaker support in the shifted basis \(\mathcal B\) is as follows.
For a vector fixed by the last row \(l_4\), the support is
\(N_4\diag_E(U_E^1,1)(H\cap P_4)\). Indeed
\(l_4\frP^a=(T^{l-1},T^j,T^j,T^l)\OO_F\);
the four entries to test on \(b\in\GL_2(\OO_E)\)
are the \(X\)-coefficients of
\(b_{21}/c,Xb_{21}/c,b_{22},Xb_{22}\), with \(c=X+p\).
Thus \(b_{21}/c\in\pp_E^{a-1}\) and
\(b_{22}-1\in\pp_E^a\), as required. There is a second
support assertion on the subgroup fixing \(b_1=1\). If \(u b h\)
fixes \(b_1\), \(b^{-1}b_1=h b_1\in b_1+\pp_{D_0}^a\);
hence \(b\) has zero lattice translation and its first \(E\)-column
is \((1,0)^t\bmod\pp_E^a\). On the finite matrices
\(\left(\begin{smallmatrix}1&s\\0&\upsilon\end{smallmatrix}\right)\),
central scaling and the same delta vector force \({\upsilon}=1\).
The Whittaker support on this subgroup is consequently
\(N_4\diag_E(1,U_E^1)(H\cap\operatorname{Stab}(b_1))\).

Write \(P_{\rm grp}\) for the upper grouping change. The matrix \(U'P_{\rm grp}\) is block upper with upper-left
block \(I_2\) and lower-right block \(V=n(p+p_Z)\).
In particular \(V\) fixes the first column and preserves the
period-two quadratic chain. Here \(D'=\diag
(I_2,T^{a-1}I_2)\). For each element in the source projector
factor its \(U'P_{\rm grp}\)-conjugate into upper and lower terms in
\(H_4\). The \(D'\)-conjugated lower term is in the \(H\);
its right scalar never changes support. The upper term's two
diagonal blocks \(u_1,u_2\) belong to
\(H_2=1+\frP_2^a\) and are unaffected by \(D'\).
Any remaining upper off-diagonal block may be removed on the left.

In the original integral a nonzero projected value at
\(\diag(g,I_2)\) requires a nonzero automorphic value
at \(\diag(g u_1,I_2)\), after removal of the
remaining upper blocks. Thus \(g\in N_2 M_{U_E^1}H_2\) in the
\((1,X)\)-basis. To see this directly, the lower-left block of a
matrix \(u\diag_E({\upsilon},1)h\) can vanish only if the
lower-left block of \(h\) vanishes, so its upper-left block belongs
to \(N_2 M_{\upsilon} H_2\). The right ordinary projection forces the
independent row condition
\(e_2g-e_2\in(T^j,T^l)\), by exactly the upper-block pairing
of \S\ref{rev-period-calc-7}. Write \(\upsilon=\upsilon_0+\upsilon_1X\). The last row of \(M_{\upsilon}\) is
\((\upsilon_1,\upsilon_0+p\upsilon_1)\); hence the remaining \(\upsilon\) lies in \(U_E^a\)
and \(g\in N_2H_2\).

For the dual, the same first-row lower-block pairing of \S\ref{rev-period-calc-7} cuts
the column to \(T^{j+1}\OO_F\oplus T^l\OO_F\),
of self-dual volume one, and removes it with the ordinary character.
At zero column write \(R=M_Y\), \(C=M_B\) in the auxiliary
coordinates. Since \(\Phi_S=P^2\) its cubic coefficient is zero.
In \eqref{rev-unr-polynomial} this means \(V_0=I_2\) and
\(P_0(C^{-1})R=\left(\begin{smallmatrix}I&*\\0&I\end{smallmatrix}\right)\),
where \(P_0(g)\) is the block Weyl matrix of \eqref{rev-unr-polynomial}.
Using the right scalar of \(R\), test support at \(P_0(g)R\).
This is \(\diag(I,gC)\) times that upper block.
After conjugation by the grouping matrix \(P\) fixed above and multiplication by
a projector element, a nonzero automorphic value is required at
\(\diag(I,VgCV^{-1}u_2)\), up to left upper blocks
and the right ordinary factor. It fixes \(b_1\). The
first-column support just proved gives
\(VgCV^{-1}\in N_2 M_{U_E^1}H_2\).
\S\ref{rev-period-calc-7} lower-block pairing independently forces
\(g^{-1}e_1-Ce_1\in (T^l,T^j)^t\).
The matrix \(C\) and its inverse preserve this lattice.
In fact \(B=[(n+n_Z)/T+(p+p_Z)Z/T]^2\), and \(M_Z\) raises
the auxiliary chain while \((n+n_Z)/T\) is a unit. Both
\(V\) and \(V^{-1}\) preserve the same lattice and fix \(e_1\).
Therefore the condition on the first column forces the remaining
\({\upsilon}\in U_E^a\), using \(M_{\upsilon}e_1=(\upsilon_0,\upsilon_1)^t\).
Hence \(g\in N_2 H_2 C^{-1}\).

On these two domains the source ordinary traces are exactly \S\ref{rev-period-calc-7}
block traces, also for the converse support. The lower
quadratic test has the opposite ordinary value on \(H_2\) after
the upper elimination of \S\ref{rev-period-calc-4} or \S\ref{rev-period-calc-6}; its scalar on \(C^{-1}\)
is its field value. Thus the two quotient measures are
the same. The central and spectral transport gives \eqref{rev-period-eq-4-2} for
the lower unramified tests of \S\ref{rev-period-calc-4} and \eqref{rev-period-eq-6-1} for all lower
scalar-minimal ramified tests, with the field action on
\(F^\times U_E^1\). The stated label alignment identifies these values with the two rank-two computations. Both support bounds use the upper-unipotent character on the finite cuspidal component; its Weyl coefficient is retained.

The congruence criterion for using a repeated quadratic coefficient
can be read in the \(K\)-basis \((1,X)\). If the polynomial of
\(X\) over \(K\) has coefficients \(p_K,n_K\), choose \(p_*,n_*\)
in \(F\), with \(p_*\in T\OO_F,\ v_F(n_*)=1\). It suffices that
\[
 v_K(p_K-p_*)\ge\lceil(a+1)/2\rceil,\qquad
 v_K(n_K-n_*)\ge\lceil(a+2)/2\rceil.
\]
Indeed the difference of the two companions has only entries \(12,22\).
The two inequalities put it in \(\frP^{a+1}\) on the chain
of weights \(0,1\), hence the difference after multiplying by
\(T^{-a}\) is in \(\frP^{1-a}\), the annihilator of the ordinary character on \(1+\frP^a\). At \(a=1\) the scalar
leading residue \(y\) gives \(p_*=0,n_*=yT\). Thus the ordinary
coefficient can always be made repeated at Swan one. The extended
type at the finite and uniformizer factors is checked separately below.

For the matched Swan-one test on the repeated stratum, let \(a=t=1\)
and \(\overline{n_Z/T}=y\), retaining the type of \S\ref{rev-period-calc-11}. Put
\(c=X+p\), \(Q=q^2\), \(\ell_\pi(b)=\Lambda(b I_2(E))\), and let
\(\theta\) be the regular \(k_2^\times\)-character of the finite
cuspidal \(\sigma_f\), up to its finite Frobenius orbit. In the
quadratic \((1,X)\)-coordinates we can use \(M_X\) for the test
coefficient and write \(\vartheta_\tau\) for the resulting field label. Indeed \(M_Z-M_X\) has only the last column nonzero,
with entries in \(T^2\OO_F,T\OO_F\). The ordinary character on \(H_2=1+\frP_2\) is unchanged and
\(M_X M_Z^{-1}\in H_2\). Residue units are scalar and all field
principal units belong to \(H_2\), so the full inducing group
\(J_2=E^\times H_2\) is the same. The same observation over \(K\)
allows this common coefficient in the lifted type. On \(c\), an
\(F\)-rational matrix, the lifted character is
\(-\vartheta_\tau(c)^2\): write it as \(M_Z h\), \(h\in H_2(F)\),
and apply Theorem~\ref{thm:quadratic-unramified-unit-lift} at \(Z\). The ordinary character of \(h\) over
\(K\) is trivial by trace, and its value over \(F\) has square one.

We use the raw \S\ref{rev-period-calc-11} vector in the basis
\((1,X,c\omega,Xc\omega)\). Its generic character is \eqref{rev-unr-generic} at
\(a=1\), so the transport \eqref{rev-unr-integral-transport} applies without an extra projector.
The first integral is \(C_0=\vol((N_2\cap H_2)\backslash H_2)\):
the mirabolic support gives \(N_2H_2\), since \(U_E^1\subset H_2\),
and the opposite ordinary values cancel. In the dual write its argument
as \(P_0(g)n_+(v e_2)\), with \(e_2=(0,1)\). Right lower off-block
matrices \(n_-(L)\) with first row in \((\OO_F,T\OO_F)\)
and second row zero belong to the \(H\) with trivial ordinary
value. Their left conjugates are upper unipotent with generic value
\(\psi_1((Lv)_1)\): the other potential simple-root contribution
is \(T(Lg^{-1})_{21}=0\). Thus \(v\in T^2\OO_F\oplus
T\OO_F\), of self-dual volume \(q^{-1}\), since
\(T\OO_F\) is self-dual for \(\psi_1\). On precisely this
lattice \(n_+(ve_2)\in H\) acts trivially.

On the quadratic support take \(g=M_b {\varkappa}\) after the left quotient,
with \(b\in E^\times\), \({\varkappa}\in H_2\). Right multiplication by
\(\diag({\varkappa},I_2)\) removes \({\varkappa}\) at \(P_0(M_b{\varkappa})\)
with the ordinary value canceled by the test. On the \(E\)-basis
\((1,\omega)\), \(P_0(M_b)=\left(\begin{smallmatrix}0&c^{-1}\\cb&0
\end{smallmatrix}\right)_E\). If it belongs to \(N_4J\), and \(j\)
is the lattice translation of its \(J\)-factor, the determinant gives
\(2j=v_E(b)\). The image of every lattice under the last coordinate
row of this matrix is also the image under that row of the lattice
translated by \(1+v_E(b)\), since its second output is \(cb\) times
the first input and both \(E\)-coordinates range over the same
ideal. The left upper unipotent fixes this row, and the images of
all lattices distinguish integral translations (two successive
lattice steps multiply the image by \(T\)). Consequently
\(j=1+v_E(b)\), hence \(v_E(b)=-2\).

Conversely the matrix on that
shell is \(c^{-1}\left(\begin{smallmatrix}0&1\\c^2b&0\end{smallmatrix}\right)_E
\in J\). Choose \(b=c^{-2}\alpha\), \(\alpha\in k^\times\), modulo
\(U_E^1\). These are disjoint quotiented \(H_2\)-cells, of measure
\(C_0\) each because \(c^2/n=1+pc/n\in U_E^1\). Their determinant
weights are \(q^{2z}\). Apply \eqref{rev-unr-integral-transport} and the additive-character
transport in \eqref{rev-unr-jpss}. The complete automorphic epsilon factor is
\[
 q^{2(1/2-z)} C\sum_{\alpha\in k^\times}
   (\chi_E\omega_\tau)(\alpha)B_f\!\begin{pmatrix}0&1\\\alpha&0\end{pmatrix},
 \qquad C=\omega_\pi(T)\omega_\tau(T)^2\ell_\pi(c)^{-1}
                         \vartheta_\tau(c^2)^{-1} .
\]
Here \(B_f\) is the normalized finite Whittaker coefficient of the
delta vector. In fact its operator expression is
\(B_f(A)=q^{-1}\sum_{x\in k}\Psi(x)\tr\,\sigma_f(A n(x))\),
since finite projection onto the Whittaker eigenspace has rank one.
For \(A\) in the sum, \(An(x)\) has trace \(\alpha x\) and determinant
\(\alpha\). Green's finite cuspidal character formula is zero at
split regular classes, gives \(-\theta(z)-\theta(z^q)\) at the
nonsplit eigenvalue pair, and \(-\theta(z)\) at the single eigenvalue
of the nonscalar Jordan class (\(x=0\)). Grouping the terms by
\(z\in k_2^\times\) and substituting its inverse gives
\[
 -q^{-1}G_{k_2}\big((\theta\,[(\chi_E\omega_\tau)\circ N])^{-1},\Psi_K\big),
 \qquad G_{k_2}(\xi,\Psi_K)=\sum_{u\in k_2^\times}\xi(u)\Psi_K(u),
 \quad \Psi_K=\Psi\circ\Tr_{k_2/k} .
\]
Indeed \(x=\Tr(z)/N(z)=\Tr(z^{-1})\). This evaluation
keeps the entire finite cuspidal Weyl coefficient.

For the arithmetic expression, let \(R=\mathrm{BC}_K\tau\). Its
dual and \(\Pi_0\) have the same ordinary character on
\(1+\frP_{2,K}\), since this is a character of order two.
On the common whole inducing group the ratio of their characters
is trivial there, hence is \(\mu\circ\det\) for a unique tame or
unramified \(K^\times\)-character \(\mu\). Indeed on field residue
units the determinant is the residue square, which is bijective,
and the determinant of \(M_X\) has valuation one. Thus
\(\Pi_0=R^\vee(\mu\circ\det)\). The restriction of \(\mu\) to
\(k_2^\times\) is regular since the two inertia constituents are
inequivalent. Write \(D=EK\), still allowing purely inseparable
quadratic type fields over the ground field.

An equal-rank JPSS calculation in rank two gives its complete
arithmetic factor directly. We use the type seed of \(R\) and the
opposite seed of its dual twisted by \(\mu\circ\det\); the product
is \(\mu(\det g)1_{N_2J_{2,K}}(g)\). If \(b=b_0+b_1X\), its
bottom row is \(l(b)=(b_1,b_0+pb_1)\) at \(M_b\). On
\((N_2\cap H_{2,K})\backslash J_{2,K}\) the quadratic cells for
\(b\bmod U_D^1\) have equal Haar volume by right translation and
normality of \(H_{2,K}\); averaging \(l(b){\varkappa}\) distributes the row
uniformly on \(l(bU_D^1)\). Indeed \(H_{2,K}\) preserves the dual
lattice congruence, and the multipliers from \(U_D^1\) are already
transitive on the row orbit. Thus the first integral is a common
positive constant times the Tate integral on \(D^\times\) of
\(\Phi(l(b))\) against \((\mu\circ N_{D/K})(b)|N_{D/K} b|^z\).
For the transformed pair, \(w_2g^{-t}=(g/\det g)w_2\), so its
joint support is \(gw_2\in N_2J_{2,K}\), the determinant character
is inverted, and its test function becomes \(\widehat\Phi(l(b)w_2)\).
The exact pairing is
\(l(b)w_2\cdot l(d)=[X](b^\sigma d)\), where \(X^\sigma=X+p\)
(and \(\sigma=1\) for an inseparable field). The row linear map
has unit determinant.

The dual character and Haar form therefore
give exactly Tate's transform on \(D\) for the additive character
\(d\mapsto\psi_K(T^{-1}[X]d)\). Its conductor ideal is
\(\pp_D^4\), and its restriction at \(TX\alpha\),
\(\alpha\in k_2\), is \(\Psi_K(\alpha)\). The tame Tate sum has
shell \(TX\), norm \(T^2 n\), with residue character \(\mu^2\).
Changing the additive character back to \(\psi_K\) multiplies by
\(\mu(T)^4 Q^{4(1/2-z)}\). Since the rank-four Weil induction
constant is one, the exact required factor over \(F\) is
\[
 q^{2(1/2-z)}\,\mu(T^2/n)\,q^{-1}G_{k_2}(\mu^{-2},\Psi_K).
\]
The self-dual measure in the last Tate step can also be checked on
the shell directly. The lattice \(\OO_D\) has measure
\(Q^2\) because its dual is \(\pp_D^4\); the Fourier
transform of the inverse-tame test on units at \(TX\) gives the
factor \(Q\,G_{k_2}(\mu^{-2},\Psi_K)\). Multiplying by
\(|TX|_D^{1-z}=Q^{-3(1-z)}\) is
$Q^{-3(1/2-z)}Q^{-1/2}G_{k_2}(\mu^{-2},\Psi_K)$, which is the factor obtained from the preceding shell computation.

On residue units \(\mu^2=\lambda_0|_{k_2^\times}
(\omega_\tau\circ N_{k_2/k})\). Also
\(\mu(n)=-\lambda_0(c)\vartheta_\tau(c^2)\) and
\(\mu(T^2)=\lambda_0(T)\omega_\tau(T)^2\).
Under the \S\ref{rev-period-calc-11} scalar alignment on \(F^\times U_E^1\), comparison
holds for every matched Swan-one test if
\[
  \ell_\pi(c)=\lambda_0(c),\qquad
  \theta(\chi_E\circ N_{k_2/k})=
  \lambda_0|_{k_2^\times}\quad\text{up to finite Frobenius}.
\]
These two conditions also follow from equality for all these tests.
Twist the test tamely. Its residue central character can be varied
arbitrarily since squaring is bijective; the scalar prefactors in
the equality cancel up to the fixed ratio of the displayed two
uniformizer labels. Mellin inversion gives proportionality of the
two sums on each norm fiber for the two finite characters
\(\xi_A=\theta(\chi_E\circ N)\), \(\xi_0=\lambda_0|_{k_2^\times}\).
These agree on \(k^\times\) by the scalar alignment. Write a norm
fiber as \(d L\), with \(d\in k^\times, L=\ker N\), and remove
its common scalar. The resulting sums are
\(\sum_{v\in L}\xi_i^{-1}(v)\Psi(d\Tr(v))\) for all
nonzero \(d\); at zero both vanish by regularity. Fourier inversion
at trace zero, whose unique point in \(L\) is 1, forces the
proportionality scalar to be one. Every other trace fiber consists
of \(v,v^{-1}\), so character independence on \(L\) yields
\(\xi_A|_L=\xi_0|_L\) or \(\xi_0^\sigma|_L\). Since
\(k_2^\times=k^\times L\) this proves the claim. The uniformizer
and finite alignments do not follow just from equality on
\(F^\times U_E^1\) alone.

More generally, take
any \(a\ge1\), the same field \(E\), and the same inducing coefficient
\(T^{-a}M_X\) in the quadratic test and the repeated stratum.
Assume
\[
 (\chi_E\vartheta_\tau)|_{U_E^1}=1,\qquad
 (\lambda_0\lambda_{\tau,K})|_{U_D^1}=1,
 \quad D=EK.
\]
The second equality again gives \(\Pi_0=R^\vee(\mu\circ\det)\)
with \(\mu\) tame. The first allows the raw automorphic period. The
conditions are realized at every \(a\): under the natural principal
alignment \(\lambda_0|_{U_D^1}=\chi_E\circ N_{D/E}\), choose
\(\vartheta_\tau|_{U_E^1}=\chi_E^{-1}\). This agrees on \(U_E^a\)
with the test's ordinary restriction by the first diagonal
\(E\)-block of the quartic type. Extend over \(E^\times\) and use
Theorem~\ref{thm:quadratic-unramified-unit-lift} to lift the test. Its unramified sign is trivial on units.

In the first period the support after quotient is
\(M_{U_E^1}H_2\), \(H_2=1+\frP_2^a\), by the mirabolic support. Its identical positive summands are the cells
of \(U_E^1/U_E^a\); their character weights are precisely
\(\chi_E(u)\vartheta_\tau(u)=1\). Indeed \(N_2\cap J_2=N_2\cap H_2\):
an upper unipotent approximated by \(M_u\) with error in
\(\frP_2^a\) has integral unit \(u\) and its bottom row
forces \(u\in U_E^a\). Right translation gives every cell the
same quotient measure since \(E^\times\) normalizes \(H_2\).
The weighted source generic character is
\(\psi_a(u_{12}+T^a u_{23}+u_{34})\). In the dual support argument
the first lower-block row is now \((T^j\OO,T^l\OO)\),
\(j=\lfloor a/2\rfloor, l=\lceil a/2\rceil\). The same conjugation
forces \(v\in(T^{l+1}\OO,T^{j+1}\OO)\), where
\(n_+(ve_2)\) belongs to the ordinary group with trivial
value. Its self-dual volume for \(\psi_a\) is
\(q^{a+1-(l+j+2)}=q^{-1}\). The last-row translation and determinant
are independent of \(a\), so again \(v_E(b)=-2\). In each residue
shell write \(b=c^{-2}\alpha u\), \(u\in U_E^1/U_E^a\). The
\(u\)-weight is \(\chi_E(u)\vartheta_\tau(u)=1\), giving exactly
the same total positive Haar measure as the first integral.
Basis transport by \(\diag(I_2,T^a I_2)\) in \eqref{rev-unr-integral-transport}
and additive-character transport produce
\[
 -q^{(4a-2)(1/2-z)}\omega_\pi(T)^a\omega_\tau(T)^{2a}
 \ell_\pi(c)^{-1}\vartheta_\tau(c^2)^{-1}q^{-1}
 G_{k_2}((\theta[(\chi_E\omega_\tau)\circ N])^{-1},\Psi_K).
\]
In the rank-two Tate transfer on \(D\), replace \(H_{2,K}\) by its
depth-\(a\) subgroup.

On each \(b U_D^a\) the bottom row
\(l(b)H_{2,K}\) equals \(l(bU_D^a)\). At \(b=1\) these two sets
are \((0,1)+(T^j,T^l)\OO_K\) by the matrix and row formulas.
The equality for every \(b\) follows by conjugating \(H_{2,K}\) with
\(M_b\) and the equivariance \(l(d)M_b=l(db)\). Haar is uniform
on the orbit by transitivity of the multipliers. The additive
character \(d\mapsto\psi_K(T^{-a}[X]d)\) has conductor ideal
\(\pp_D^{2a+2}\) and tame shell \(T^a X\), norm \(T^{2a}n\).
Returning to \(\psi_K\) gives the arithmetic factor
\[
 q^{(4a-2)(1/2-z)}\mu(T^{2a}/n)\,q^{-1}G_{k_2}(\mu^{-2},\Psi_K).
\]
The same uniformizer sign and finite residue alignment are sufficient
and necessary over all tame changes of any of these tests. Without
the first principal-character condition, the original raw integral
vanishes by character orthogonality on \(U_E^1/U_E^a\); without
the second, the two rank-two characters can differ on \(U_D^1\)
and the asserted tame Tate sum does not follow.

Lemma~\ref{lem:native-quadratic-common-tate} applies to the product
of field labels \(\varphi=\lambda_0\lambda_{\tau,K}\) on \(D^\times\).
Consequently the whole arithmetic factor at common coefficient is
\[
 [\varphi(T)]^{2a}Q^{4a(1/2-z)}
 \eps_D(z,\varphi, d\mapsto\psi_K(T^{-a}[X]d)).
\]
Here the tensor determinant is \((\omega_{\Pi_0}\omega_R)^2\).
In the inertia-orbit-two setting \(\varphi\) is ramified, since an
unramified quotient of the inducing characters would give an
unramified determinant twist of the dual lifted test. In particular
the resulting Swan over \(K\) is
\(2a-1+\Sw_D\varphi\). The canonical Tate factor
retains the wild character and its Gauss phase when
\(\varphi\) is wild; no tame replacement is made.
\end{proof}

\subsubsection{The generic character at positive derived level}
\label{rev-period-calc-13}

\begin{proposition}[The generic character at positive derived Swan]\label{rev-period-prop-13}
For a period-two pair with rational leading residue and positive
derived Swan as in Proposition~\ref{rev-period-extraction}, the cyclic
basis realizes the generic character of the interior type. If the
quadratic test has a different break or a different leading residue,
the quartic pair factor is the interior factor of
Lemma~\ref{rev-period-arithmetic}.
\end{proposition}
\begin{proof}
We use the rational approximant \(x\) preceding
Lemma~\ref{rev-period-approx}, taking \(x=X\) for a repeated coefficient.
Put \(E=F[x]\), \(D_*=KE\), \(\gamma=T^{-a}x\), and \(r=2a-1\).
For positive derived Swan \(u\), put
\(j=\lceil u/2\rceil\) and \(s=\lfloor u/2\rfloor+1\).
For coefficient duality put
$\psi_E(y)=\psi_F([x](xy))$, where $[x]$ extracts the coefficient
of $x$ in the quadratic power basis. This character has conductor
ideal $\pp_E$, since $[x](x(c+dx))=c+p_*d$ and $p_*\in\pp_F$.
It applies also when the quadratic field is inseparable.
Use the character adjustment in the proof of
Proposition~\ref{rev-period-extraction}, writing \(D=K[X]\)
for the adjusted field here and retaining \(D_*=KE\).
Let \(\Lambda_0\) denote the given interior extended character.
In particular \(\chi_E(1+v)=\psi_F(\Tr_{E/F}(\gamma v))\)
for \(v\in\pp_E^a\). On \(U_{D_*}^s\) the exact identity is
\[
 \Lambda_0(1+v)=
  \chi_E(N_{D_*/E}(1+v))\,
        \psi_F(\tr_F((\beta-\gamma)M_v)),\qquad
 \beta=T^{-a}X .
\]
In the range \(3\le d\le a+1\) this identity is needed only
on the indicated subgroup. For \(u<a\) the norm digits of the
interior character have first been absorbed into \(\chi_E\).
The degree-\((1-a)\) bound for the correction and the estimate
\(s+d-2\ge a\) in that proof give the recursion and invariance
on the same groups in both ranges:
\[
 H^1=U_D^1(1+P_B^s)(1+P^a),\quad
 J^1=U_D^1(1+P_B^j)(1+P^a),\quad J=D^\times J^1 .
\]
Indeed two choices changing the companion by \(P^{a+1}\)
change any multiplier of valuation \(i\) by \(P^{i+a}\):
its linear coefficient has doubled valuation at least \(i-1\).
Thus, for fixed \(u\) and \(x\), these groups agree, as does
\(\mathcal C=J\cap\GL_2(K)=D^\times(1+P_K^a)\).

For independence of the scalar character choice let \(\eta\)
be the ratio of two choices of \(\chi_E\) matching the
same \(\Lambda_0\) on \(U_{D_*}^s\). The corresponding
ordinary corrections are trivial at depth \(2s>u\).
Thus \(\eta\) is trivial on \(U_E^{2s}\), by surjectivity
of the unramified norm there. Write
\(\eta(1+v)=\psi_E(c v)\) at depth \(s\).
On \(1+P_B^s\) the ratio of the two recursive characters
is then \(\psi_E(\tr_E(A(g-I)))\), where \(A\in D_*\)
is the difference of the corestricted corrections plus
the scalar \(c\). Triviality on \(U_{D_*}^s\) forces
\(A\in\pp_{D_*}^{1-s}\) by the unramified trace pairing.
This proves equality on the full \(B\)-factor. The other
two factors of \(H^1\) carry the fixed ordinary and interior
restrictions.

Finally start with any extension of the Heisenberg type to
\(J\). On \(\mathcal C\) take its character at odd \(u\)
or the single omitted character at even \(u\), as in
Proposition~\ref{rev-period-extraction}. Denote it by \(\mu\).
Its restriction to \(\mathcal C\cap J^1\) is the prescribed
one by Lemma~\ref{rev-period-scalar-x}. Thus
\(\Lambda_0\mu^{-1}\) descends to
\(\mathcal C/(\mathcal C\cap J^1)\simeq J/J^1\), since
\(D^\times\subset\mathcal C\). Twist the extension by this
character. Every weight, including the missing one, is
translated by it. This gives precisely the selected interior
label, including its tame and uniformizer values, and hence
the central character \(\omega_{\Pi_0}|_{F^\times}\).
By the orbit bijection used in
Proposition~\ref{rev-period-extraction} the resulting quartic
representation is the prescribed one. The character identities
of Proposition~\ref{rev-period-prop-11} on the ordinary group
and the extension formulas of Lemma~\ref{rev-period-scalar-x}
therefore use the actual pair.

In both positive-derived windows \(3\le d\le2a\), \(u\ge1\), and
\(j+d-2\ge a\). For a regular tame residual character the character and period identities of Proposition~\ref{rev-period-prop-11} apply. At a positive derived
level Lemma~\ref{rev-period-scalar-x} and
Proposition~\ref{rev-period-extraction} determine the scalar on
\(X\), the principal character and the residue label.

At an equal-leading test write \(g_Z(W)=W^2+p_ZW+n_Z\) and
\(Q_Z=g_Z(X)/T\). Its exact valuation in the adjusted source field
is already determined. Set
\[
 v_*=\min\bigl(2v_F(n_*-n_Z)-2,\;2v_F(p_*-p_Z)-1\bigr).
\]
An identically zero difference has valuation \(+\infty\). Then
\[
                       v_D(Q_Z)=\min(v_*,d-2).
\]
Indeed \(Q_Z\) is the sum of the test displacement
\(((n_*-n_Z)+(p_*-p_Z)X)/T\) and the source defect
\((\Delta n+\Delta pX)/T\). Their valuations are \(v_*\) and
\(d-2\). For either summand the two potentially leading monomials
have opposite valuation parity. Multiply each summand by the unique power of $X^{-1}$ that makes its $D$-valuation zero.  The first normalized summand then has leading unit in \(k^\times\);
the unit of the second has residue in \(k_2\setminus k\).
Here \(X^2/T\) has residue in \(k^\times\), so using powers of \(X\)
preserves this distinction. Even at \(v_*=d-2\) there is no
cancellation. When \(v_*<d-2\), \(Q_Z\) belongs to
\(X^{\mathbb Z}k^\times U_D^1\), and its field action is therefore determined by the value on \(X\) from Lemma~\ref{rev-period-scalar-x}, the principal character, and the residue label identified in Proposition~\ref{rev-period-extraction}. The equal-leading
period is evaluated below. For
\(v_*\ge d-2\) the normalized endpoint has nonrational residue,
whose action can also enter at even derived level.

To determine the upper weight, write \(d=2i+\delta\), \(\delta=0,1\), and
\(v=(X^2+p_*X+n_*)/T^i\). We use the type basis
\[
              (1,X,v,Xv/T^\delta)
\]
with weights \((0,1,\delta,1-\delta)\). It is an integral chain basis:
\(v\) has depth \(\delta\); its first normalized digit is nonrational,
by the two different parities of the defect and the scalar residue of
\(X^2/T\). In the approximant module replace the last vector by
\(xv/T^\delta\), retaining the first three vectors (\(X\) as a vector
equals \(x\)). This is an \(E\)-split basis of the same chain. The
change and its inverse differ from the identity by \(P^{d-2}\), as
\(X-x\) has degree \(d-1\). Both bases have first plane \(E\cdot1\).
In the type basis multiplication by \(X\) is Hessenberg with
subdiagonal \((1,T^i,T^\delta)\). Let \(N\) be upper unipotent in
this basis and \(\psi_N(n)=\psi_F(\tr(\beta(n-I)))\).

An element of \(N\cap H^1\) fixes \(1\); writing it as \(M_e {\varkappa}\) with
\({\varkappa}\in1+P^s\) forces \(e\in U_D^s\). Every such field factor is in
\((1+P_B^s)(1+P^a)\) by the fixed-torus comparison above. In the
\(E\)-split coordinates its linear approximation modulo \(P^a\) has
vanishing lower-left block and strictly upper diagonal blocks modulo
\(P^a\): the split change modifies its increment by \(P^{s+d-2}\).
Each diagonal \(E\)-multiplier must therefore vanish modulo
\(\pp_E^a\), by applying it to the first basis vector in its
\(E\)-line and using its type weight. The off-diagonal lower
multiplier also lies in \(P_B^a\). Thus each element is \(n_E(w){\varkappa}_a\),
where \(n_E(w)\in1+P_B^s\) sends the second \(E\)-line into the first
by its off-diagonal increment, and \({\varkappa}_a\in N\cap(1+P^a)\).
Such \(n_E(w)\) is upper in the basis too, because it is the
identity on the first plane and on the quotient by that plane.
Its determinant over \(E\) is one and
\(\tr_F(\gamma(n_E(w)-I))=0\).
Consequently the simple character on both factors is exactly
\(\psi_N\).

The fixed-vector condition at level \(j\) gives \(N\cap J\subset J^1\), because \(j+d-2\ge a\), including equality at \(d=3\).
Its image in the Heisenberg quotient is isotropic by the verified
character on \(N\cap H^1\). Every extending weight of that isotropic
subgroup occurs by the nondegenerate commutator pairing. Choose the
weight \(\psi_N\) and a vector pairing to one with its functional.
Compact induction as in \S\ref{rev-period-calc-11} gives the Whittaker seed supported
on \(NJ\), of value one at 1, with global ordinary law on \(1+P^a\)
and the right scalar action on \(F^\times U_D^1\).

Suppose an element \(nM_e {\varkappa}\) of the
support fixes the first vector or last coordinate covector, where
\({\varkappa}\in1+P^j\). Then \(e\in U_D^j\). For the vector use \(n1=1\).
For the covector move \(M_e\) to the right (it normalizes the chain)
and use \(l(M_{e^{-1}}-I)\in lP^j\). If \(v_D(e^{-1}-1)<j\),
the resulting inclusions of the images of every chain ideal under
\(l\) contradict their strict decrease every two steps, as in \S\ref{rev-period-calc-4}.
Thus the type-group factor belongs to \((1+P_B^j)(1+P^a)\).
In the split coordinates it is \(b\) modulo \(P^a\), with \(b-I\in P_B^j\).
The first vector is the same in both bases.

For the row, replacing
the type coordinate covector by the corresponding split one changes
the pairing with \(b-I\) only by the covector lattice times \(P^a\),
by \(j+d-2\ge a\). A row covector of an \(E\)-line, with its specified
type weight, detects a multiplier modulo \(\pp_E^a\):
the image containment in each chain ideal follows by dualizing the same containment for the corresponding $E$-line. It follows that modulo \(P_B^a\), \(b\) has its
first \(E\)-column equal to that of the identity in the vector case
and its last \(E\)-row equal to that of the identity in the row case.
The off-diagonal bounds are those of the filtered Hom between the
two lines, so this assertion is unchanged if the second generator
has valuation one. Removing the upper \(E\)-unipotent gives the
support containments
\[
 N\diag_E(1,U_E^j)(1+P^a),\qquad
 N\diag_E(U_E^j,1)(1+P^a),
\]
respectively. The diagonal representatives here use the approximant
\(E\)-splitting. The change of basis commutes with these elements
modulo \(P^a\) since their increments have depth \(j\). No value
of the middle representation off its ordinary subgroup enters these
necessary containments.

For tests with unequal leading terms, at auxiliary scale \(a\), group the
scaled powers \((1,X,X^2/T,X^3/T)\) first by the polynomial
\(W^2+p_*W+n_*\) divided by \(T\), as in \S\ref{rev-period-calc-7}. The change is upper
unitriangular and preserves auxiliary weights \((0,1,0,1)\), since
\(p_*\in T\OO_F,\ n_*/T\in\OO_F^\times\).
The resulting columns relative to the type basis have diagonal
\((1,1,T^{i-1},T^{i+\delta-1})\). Their physical chain weights are
\((0,1,d-2,d-1)\); their excess over auxiliary weights is the
nondecreasing tuple \((0,0,d-2,d-2)\). Thus the lower triangular
factor of \(1+P_{\rm aux}^a\) after transport lies in the \(1+P^a\). The upper Whittaker exponent after transport is
\(\psi_a(u_{12}+Tu_{23}+u_{34})\). The transported multiplication
by \(X\) raises the auxiliary chain one step, and the cross term
has trace of depth \(a+1\). This proves the exact raw ordinary
law and permits \S\ref{rev-period-calc-7} probability projection.

For higher minimal
tests at \(t>a\), add \((0,2(t-a),4(t-a),6(t-a))\) to the
physical weights; the lower factor remains deep enough. As in
\S\ref{rev-period-calc-7}, \(g_Z(T^{t-a}X)/T\) is a unit preserving the auxiliary chain.
Its residue is scalar, also for \(t=a\) when the two leading residues
differ. Its right scalar survives the projection. The test
support and the original and dual integrals of \S\ref{rev-period-calc-7} now give
\eqref{rev-period-resultant-factor} with the matched principal and central labels for \(t>a\)
and for \(t=a\) with different leading residues.

For a lower minimal ramified test take \(Z=T^a\beta_\tau\); for a
lower unramified quadratic test take \(Z=T^a C\) as in \S\ref{rev-period-calc-4}.
Then \(p_Z\in T\OO_F,\ n_Z/T\in T\OO_F\).
The common scale is \(a\). The source unit \(Y=g_Z(X)/T\) has
residue \(y\in k^\times\). The test unit \(B'=\Phi_X(Z)/T^2\)
and its inverse preserve the auxiliary quadratic chain:
\(P_K(Z)/T=(n_K+n_Z)/T+((p_K+p_Z)/T)Z\) in \(\OO_K[Z]\);
its conjugate product has unit constant reduction and \(Z\) increases
the chain. This also proves the assertion for the possibly nonmaximal
quadratic order. Put \(C'=M_{B'}\).
After the polynomial regroupings the upper block change has
upper-left block \(I\), lower-right block \(V=n(p_*+p_Z)\), and its
off-diagonal block is removed on the left in the support argument of
\S\ref{rev-period-calc-11}. In the lower block the diagonal
\(T^{i-1}\diag(1,T^\delta)\) converts the split-line
coordinates \((v,xv/T^\delta)\) to a common scalar times \((v,xv)\).
Thus both two-dimensional blocks use the quadratic power basis \((1,X)\). Their ordinary radicals at level \(a\) are the same
\(H_2=1+P_2^a\), since their physical weight differences from the
auxiliary ones are constant within each block. The projector elements factor as the upper and lower factors used in the support decomposition of \S\ref{rev-period-calc-11}; the lower factors have their right
scalar action and the two diagonal upper factors belong to \(H_2\)
in these coordinates.

In the original integral the row-support containment therefore gives
\(g\in N_2M_{U_E^j}H_2\), using the upper-left block as in \S\ref{rev-period-calc-11}.
Independently the upper off-block projection of \S\ref{rev-period-calc-7} forces
\(e_2g-e_2\in(T^{\lfloor a/2\rfloor},T^{\lceil a/2\rceil})\).
The last row of an \(E\)-multiplier \(q_0+q_1x\) is
\((q_1,q_0+p_*q_1)\), forcing it into \(U_E^a\). Thus \(g\in N_2H_2\).
In the dual the lower first-row pairing gives the same column of
self-dual volume one as \S\ref{rev-period-calc-7}. At zero column the remaining lower blocks
force \(g^{-1}e_1-C'e_1\in\mathcal L=(T^{\lceil a/2\rceil},
T^{\lfloor a/2\rfloor})^t\). The \eqref{rev-unr-polynomial} identity is
\[
 P_0(g)M_Y=\diag(I,gC')
         \begin{pmatrix}I&*\\0&V_0\end{pmatrix},\qquad
 V_0=n(a_{g,1}).
\]
Here \(a_{g,1}\in T\OO_F\) is the cubic coefficient of
\(\Phi_X\), possibly nonzero. Remove only the upper off-diagonal
block on the left.

The first-vector support containment gives
\(D_1=VgC'V_0V^{-1}\in N_2M_{U_E^j}H_2\) by the lower-right block.
Both \(V,V_0\) fix \(e_1\) and preserve \(\mathcal L\), as do
\(C',(C')^{-1}\) for the lattice. Therefore
\(D_1^{-1}e_1-e_1\in\mathcal L\); its field part is in \(U_E^a\)
by its first column \((q_0,q_1)^t\). Hence \(D_1\in N_2H_2\).
Conjugate back by \(V\), which normalizes \(H_2,N_2\), obtaining
\(gC'V_0\in N_2H_2\). Now right multiplication by \(V_0^{-1}\)
preserves \(N_2H_2\) because \(V_0\in N_2\) normalizes \(H_2\).
This gives \(g\in N_2H_2(C')^{-1}\) without commuting \(V_0\) with
\(gC'\). On these two domains the converse and the values follow
from the projected ordinary law, the field action, \eqref{rev-unr-block-trace}, and
the opposite test law, as in \S\ref{rev-period-calc-7}. The same quotient volumes and central
powers therefore give \eqref{rev-period-eq-4-2} for lower unramified tests and \eqref{rev-period-eq-6-1}
for lower minimal ramified tests. The source field argument at its
displayed scale has scalar residue, so its value is fixed by the
matched \(F^\times U_D^1\) action.

For an integral-break test at \(h\ge a\), use ordinary powers of
\(T^{h-a}X\) in \S\ref{rev-period-calc-5} and \S\ref{rev-period-calc-8}. Relative to the type basis first
group by the scaled approximant polynomial (without division by
\(T\)), an upper unitriangular change whose nonidentity entries
are in \(T\OO_F\) because \(p_*,n_*\in T\OO_F\).
The physical weights are \((0,1,d,d+1)+
(0,2(h-a),4(h-a),6(h-a))\), nondecreasing, so a lower factor at
\(\lceil h/2\rceil\) lies in \(1+P^a\). The residue companion is the
nilpotent companion, and the initial upper change is the identity
modulo \(T\); hence the even-level quadratic correction agrees
with the reference as in \S\ref{rev-period-calc-5} and \S\ref{rev-period-calc-11}.

Write \(A=T^{h-a}X,\ Z=T^h C\). The source multiplier
\(g_Z(A)\) has residue \(g_Z(0)\bmod T\) in \(k^\times\).
Thus \(g_C(\beta)\in F^\times U_D^1\), where the two actions
agree. For the unramified test the two character calculations
of \S\ref{rev-period-calc-5} apply since \(2a-1<2h\).
For the ramified test of \S\ref{rev-period-calc-8}, write
\(2t_0-1\) for its minimal Swan and assume \(h\ge t_0\).
Then \(Z=T^h C_\chi+T^h\beta_{\tau_0}\) is a unit even at
\(h=t_0\), since the second term has positive valuation.
Put \(f_{\beta,K}(Y)=N_{D/K}(Y+\beta)\). We have
\[
 \frac{f_{\beta,K}(C)}{C^2}
 =\frac{N_{D/K}(Z+A)}{Z^2}\in1+T\OO_K[Z],
\]
where the norm polynomial is evaluated at \(Z\). Indeed its
nonleading coefficients are in \(T\OO_K\) and
\(Z^{-1}\in\OO_F[Z]\). Its norm to the test field is
\(f_\beta(C)/C^4\), so the inverse quotient retains the required
right action under projection and the unramified lift sign is
trivial there. Lemma~\ref{lem:native-quadratic-high-scalar}
over \(K\) therefore gives the same inverse field values as in
\eqref{rev-period-eq-8-1}. This includes \(h=a\).

For \(h=\Sw\chi<a\) transfer the twist by
Proposition~\ref{rev-period-shift}. Add \(b=T^aC_\chi\in T\OO_F\)
to both \(X,x\), taking \(b=0\) for a tame twist. In the new
companion basis the trace coefficients are unchanged and each
constant coefficient \(n\) becomes \(n+bp+b^2\), with \(p\)
the corresponding trace. Thus \(\Delta n\) changes by
\(b\Delta p\) of degree at least \(d+1\). The first defect is
still at \(d\), with the same nonrational digit. The split plane
and the operator \(\beta-\gamma\) are unchanged. On \(1+P^a\) the determinant
linearizes since the trace has valuation at least
\(\lceil a/2\rceil>h/2\) and the higher terms have valuation
at least \(a\). On \(B^\times\) replace \(\chi_E\) by
\(\chi_E(\chi\circ N_{E/F})\), since
\(\det_F=N_{E/F}\circ\det_E\) there. This multiplies the
recursive law on \(U_{D_*}^s\) by the same
\(\chi\circ N_{D_*/F}\) as the interior character. In particular
the last nonscalar digit is unchanged also for \(u<a\).
On \(D^\times\) the two labels likewise acquire
\(\chi\circ N_{D/F}\). Thus the adjusted presentation applies
to the transferred pair.

At \(t=a\) with \(\overline{X_\tau^2/T}=y\), the source and test
polynomial units can both cease to be units. Proposition~\ref{rev-period-extraction} identifies these compact types with the prescribed pair.
\end{proof}

\subsection{Quadratic tests of a repeated coefficient}

\subsubsection{Common coefficients and wild principal characters}
\label{rev-period-calc-14}

\begin{proposition}[Common coefficients with a wild residual character]\label{rev-period-prop-14}
In the repeated-coefficient case of
Proposition~\ref{rev-period-prop-11}, let the ramified test have the
same ordinary coefficient and inducing group as the source. The
quartic pair comparison holds at every Swan conductor of the
residual principal character.
\end{proposition}
\begin{proof}
Retain the repeated type of \S\ref{rev-period-calc-11} and consider a common ordinary coefficient
\(T^{-a}M_X\) with \(a\ge2\). Write \(\eta=\chi_E\vartheta_\tau\).
Assume \(\Sw_E\eta=1\), and suppose the arithmetic
principal label gives \(\varphi|_{U_D^1}=(\eta\circ N_{D/E})|_{U_D^1}\),
where \(D=EK\) and \(\varphi=\lambda_0\lambda_{\tau,K}\). Only
scalar alignment on \(F^\times\) is needed below in addition.
Choose \(d\in k^\times\) so that \(\eta(1+xX)=\Psi(dx)\) for
\(x\in k\). Replace the raw type vector in \S\ref{rev-period-calc-11} by its right
translate by \(n_+(M_d)\); in the \(E\)-basis \((1,\omega)\) this
is \(n_E(d/c)\), \(c=X+p\). In the original period a left upper
translation contributes \(\psi_F(\partial(bd'))\) on the Whittaker support \(M_b{\varkappa}\), where \(\partial(x_0+x_1X)=x_1\),
\(b\in U_E^1\), \({\varkappa}\in H_2=1+\frP_2^a\),
and \(d'={\varkappa}(d)\in dU_E^a\). This cancels \(\eta(b)\), giving
exactly the positive volume \(C\) of the original support.

It suffices to compute the dual shell \(v_E(b)=0\). Indeed the
local functional equation makes the determinant-shell series times
\(C^{-1}\) a single monomial, since both Euler factors are one.
A nonzero evaluation at one shell determines its whole value. In
the dual, write \(g=M_b{\varkappa}\) and move \(\diag({\varkappa},I_2)\)
to the right; its ordinary character cancels that of the test.
The resulting upper right block is \(R=M_{d'}+h\partial\), where
\(h\in E\) ranges with the original self-dual column measure.
Indeed the first column of \({\varkappa}M_d\) is \(d'\); subtract \(M_{d'}\)
and change the second column by the affine map with linear part
\({\varkappa}\), of unit determinant. For the rest of the shell calculation
write \(d_1=d'\), \(D_1=bd_1=u+vX\), \(H=h/d_1=h_0+h_1X\),
and \(\delta=1+h_1\). The change \(h\mapsto H\) preserves measure.

On the support, the determinant shows the \(J\)-factor has zero lattice
translation. In the coordinates \((E,E)\) with second summand
scaled by \(c\) as in \S\ref{rev-period-calc-11}, the diagonal block weights are \((0,1)\).
The lower diagonal shear of the left \(N_4\)-factor is \(1+t\partial\),
\(t\in F\). Then \((1+t\partial)M_b\) and
\((1+t\partial)M_b(M_{d_1}+h\partial)\) agree with multiplications
to endomorphism depth \(a-1\) and \(a\), respectively, since
\(J=\GL_2(\OO_E)H_4\) on that determinant shell.
For an operator \(M_A+M_B\partial\), approximation by multiplication
to depth \(L\) is equivalent to \(v_E(B)\ge L+1\), by evaluation
at \(1,X\). Write \(z^\sigma\) for the conjugate with
\(X^\sigma=X+p\) (the identity if inseparable). The product rule
\(\partial(xy)=(\partial x)y+x^\sigma\partial y\) yields
\[
 v_E(t)\ge a,\qquad
 v_E(bh+t[D_1^\sigma+\partial(bh)])\ge a+1.
\]
Since \(v_E(t\partial(bh))\ge v_E(bh)+a-1\) this forces
\(v_E(H)\ge a\). In particular \(\delta\) is a unit.

Exact block elimination now gives
\[
 P_0(M_b)n_+(R)=n_+((M_b R)^{-1})
 \diag(R^{-1},M_bR) n_-(R^{-1}).
\]
The right lower off-block factor acts trivially: \(R^{-1}\) differs
from multiplication by a unit by an operator \(M_B\partial\) with
\(v_E B\ge a\), hence this error belongs to the ordinary
off-block (shift \(+1\)). The multiplication gives an \(E\)-linear
lower unipotent with coefficient in \(c\OO_E\), trivial in
the residue representation and of determinant one. The left upper
phase is \(\psi_F(\delta^{-1}\partial(D_1^{-1}))\).

For any invertible quadratic matrix whose bottom row is that of
\(M_e\), write \(g=n(x)\diag(r,1)M_e\) uniquely.
On our diagonal-block pair this decomposition gives
\[
 \begin{gathered}
 e_1=d_1^{-1}/\delta,\qquad r_1=\delta,\qquad x_1=h_0,\\
 s=vh_0+(u+pv)h_1,\qquad e_2=D_1+s,\qquad
 r_2=\delta N(D_1)/N(D_1+s),\\
 x_2=\frac{u(u+s)h_0+nv[s+h_1(u+s)]}{N(D_1+s)}.
 \end{gathered}
\]
Indeed the quadratic matrix of \(M_{D_1}(1+H\partial)\) is obtained
by multiplying \(M_{D_1}\) by
\(\left(\begin{smallmatrix}1&h_0\\0&1+h_1\end{smallmatrix}\right)\).
Both \(e_i\) are units. Diagonal-block support forces
\(r_i\in U_F^l\), \(l=\lceil a/2\rceil\): each diagonal block of
\(n^{-1}\diag(g_1,g_2)\in J\) agrees with a field
multiplier modulo \(\frP_2^a\), and the zero lower-left
block makes those multiplier diagonal entries units. Dividing on
the right by \(M_{e_i}\) and examining the bottom row forces the
remaining multiplier into \(U_E^a\); the determinant of \(H_2\)
is in \(U_F^l\). Conversely these \(r_i\) give ordinary
factors of value one: \(\tr(M_X E_{11})=0\), also
after conjugating by the field units. The finite diagonal coefficient
forces \(\bar e_1=\bar e_2\), equivalently \(b d_1^2\in U_E^1\).
On \(v_E H\ge a\), the condition \(r_1\in U_F^l\) says precisely
\(h_0,h_1\in T^l\OO_F\); then \(r_2\in U_F^l\) automatically.
Thus the preceding necessary conditions and finite test also suffice.

The relative field character at \(H\) compared with \(H=0\)
is \(\chi_E(\kappa)\), where
\[
 \kappa=\frac{1+s/D_1}{\delta}
       =1+\frac{vH^\sigma}{D_1\delta}\in U_E^a.
\]
This uses \(\ell_\pi(e)=\chi_E(e^2)\) on principal units, followed
by the exact ordinary law
\(\chi_E(\kappa)=\psi_a(\Tr_{E/F}(X(\kappa-1)))\).
The change of the left upper phase is trivial since
\(\partial(D_1^{-1})\) is integral and \(\delta\in U_F^l\).
The linear term in \(x_1+x_2\) is
\(pv(uh_0+nv h_1)/N(D_1)\), exactly the linear term of the
ordinary trace just displayed. All its nonlinear trace terms are
in \(T^{2l+1}\) because \(p\in T\OO_F\). In the quadratic
terms of \(x_1+x_2\) reduce the coefficients modulo \(T\): setting
\(p=n=0\) in the remaining expansion gives
\(h_0(vh_0+uh_1)/(u+vh_0+uh_1)\). Thus for odd \(a\) all
remaining terms are trivial; for \(a=2l\) the exact residue phase is
\[
  \Psi((\bar v/\bar u)\,\bar H_0^2+\bar H_0\bar H_1),
  \qquad \bar H_i=\overline{h_i/T^l}.
\]
Terms of degree at least three vanish since \(3l\ge a+1\).
The self-dual column volume is \(q^{a+1-2l}\); for even \(a\) the
\(\bar H_1\)-sum forces \(\bar H_0=0\), with normalized mean
\(q^{-1}\). The column integral of this relative phase is one
in both parities.

On \(b=d_1^{-2}B\), \(B\in U_E^1\), the remaining principal
weight is \(\eta(B)\psi_F(\partial(d_1/B))=1\), since
\(d_1/d\in U_E^a\) and \(B^{-1}\equiv B\bmod\pp_E^2\).
The constant is \(\ell_\pi(d_1^{-1})\vartheta_\tau(d_1^{-2})=
\ell_\pi(d^{-1})\vartheta_\tau(d^{-2})\); the change is the square
of \(\eta\) on \(U_E^a\). All cells have the same measure as in
the first integral. The determinant is a unit on this shell.
The functional equation and \S\ref{rev-period-calc-11} basis and additive transports give
\[
 q^{4a(1/2-z)}\omega_\pi(T)^a\omega_\tau(T)^{2a}
               \ell_\pi(d^{-1})\vartheta_\tau(d^{-2}).
\]
On the arithmetic side \S\ref{rev-period-calc-11} Tate character \(\varphi\) has
Swan one. For \(\psi_D(x)=\psi_K(T^{-a}\partial x)\) the shell is
\(T^a d\); writing a unit modulo \(U_D^2\) as \(r(1+xX)\), the
\(x\)-sum forces \(r=1\), since \(\varphi(1+xX)=\Psi_K(dx)\).
The additive value at \(T^ad\) itself is one. The transported
Tate term is therefore \(q^{4a(1/2-z)}\varphi(T^a/d)\), which
is the displayed analytic factor by Theorem~\ref{thm:quadratic-unramified-unit-lift} on scalars and
\(\ell_\pi|_{F^\times}=\lambda_0|_{F^\times}\). This equality
holds for every tame residue and uniformizer label compatible with
those scalar restrictions; the two principal alignments stated in
the first paragraph are the input for the wild character.

Let
\(1\le j=\Sw_E\eta<a\), \(\eta=\chi_E\vartheta_\tau\),
and retain the common coefficient \(T^{-a}M_X\). Put
\(\psi_0(x)=\psi_F(\partial x)\), \(\partial=[X]\), whose conductor
ideal is \(\pp_E^2\). Write \(J=j-1\). Choose \(d\in E^\times\)
of valuation \(-J\) and critical residue so that
\[
 I_+=\int_{U_E^1}\eta(B)\psi_0(dB)\,d^\times B\ne0,
 \qquad I_-=\int_{U_E^1}\eta(B)^{-1}\psi_0(dB)\,d^\times B.
\]
Such a residue is unique. Integration over the last digit
\(1+x\varpi_E^j\) kills every other unit coset in the nonzero Tate
sum. We use the right translate by \(n_+(M_d)\) as in the preceding
Swan-one computation. The original integral is \(I_+\) times a
common positive volume. The translation has first column
\(d_1={\varkappa}(d)\in dU_E^a\) for \({\varkappa}\in H_2\); replacing \(d\) by
\(d_1\) in the original additive phase changes it trivially because
\(v_E(d) +a\ge2\).

For the arithmetic comparison assume
\(\varphi|_{U_D^1}=(\eta\circ N_{D/E})|_{U_D^1}\),
\(\ell_\pi(T)=\lambda_0(T)\), and
\(\ell_\pi(d)=\lambda_0(d)\), with \(D=EK\). The last condition
follows from the existing scalar and principal alignment for even
\(J\); for odd \(J\) it is the additional uniformizer alignment.

It suffices to compute the dual shell \(v_E b=2J\), because the functional equation and the determinant cut eliminate the other shells exactly as in \S\ref{rev-period-calc-11}. In the
\((E,E)\) coordinates with second summand scaled by \(c\),
write \(R=M_{d_1}(1+H\partial)\) for the total upper block,
\(H=h+{z_{\rm c}}X\). The original column measure is \(q^J\) times the
self-dual coordinate measure \(dh\,d{z_{\rm c}}\), since \(|N(d_1)|=q^J\).
For a nonzero automorphic value the determinant fixes the translation
of the \(J\)-factor to be \(J\). Applying the two lower-block approximations of the preceding Swan-one calculation at endomorphism depths
\(a+J-1\) and \(a+J\), gives a scalar shear \(t\in F\) with
\[
 v_E t\ge a-J,\qquad
 v_E(bd_1H+t[(bd_1)^\sigma+\partial(bd_1H)])\ge a+J+1.
\]
As \(a-J\ge2\), this forces \(v_E H\ge a-J\): both \(t (bd_1)^\sigma\)
and any permissible error are in \(\pp_E^a\), while the
\(t\partial\) term is strictly deeper than its argument. The block Gaussian decomposition and rank-two diagonal toric formulas from that calculation apply. Indeed the derivative coefficient of
\(R^{-1}\) has valuation \(v_E H+J\ge a\), so the right lower
block is principal \(E\)-unipotent times ordinary of value
one. The \(e_i\) now both have valuation \(J\). Divide them by a
common \(E\)-scalar of valuation \(J\) to apply the same diagonal
support criterion. In particular \(\bar{e_1/e_2}=1\) is equivalent
to \(b d_1^2\in U_E^1\).

Put \(J=2L+{r_J}\), \({r_J}\in\{0,1\}\),
\(D_0=T^{-L} b d_1=u+vX\), \(A=N(D_0)\), so \(v_F A={r_J}\).
Set \(l=\lceil a/2\rceil\), \(r=\lceil(a-J)/2\rceil\),
\(s=vh+(u+pv){z_{\rm c}}\), \(\delta=1+{z_{\rm c}}\), \(A'=A+p v s+s^2\).
Invariant under scalar rescaling of \(bd_1\), the two toric tests
are \(r_1=\delta\in U_F^l\) and \(r_2=\delta A/A'\in U_F^l\).
Thus \(h\in T^r\), \({z_{\rm c}}\in T^l\), and
\(p v s+s^2\in T^{l+{r_J}}\). Always \(s\in T\).
The left phase \(\psi_F(\delta^{-1}\partial((bd_1)^{-1}))\)
is independent of \({z_{\rm c}}\) since \(l>L+{r_J}\). All field factors
relative to \(H=0\) reduce exactly to
\[
 \chi_E(\kappa),\qquad \kappa=1+\frac{v H^\sigma}{D_0\delta},
 \qquad v_E(\kappa-1)\ge a-j.
\]
To see the scalar factor explicitly the diagonal multipliers are
\(e_1=d_1^{-1}/\delta\), \(e_2=T^L(D_0+s)\), so
\(\kappa=(e_1e_2)/b\). On principal units the field action is
\(\ell_\pi(x)=\chi_E(x^2)\), by the ordinary law fixed in \S\ref{rev-period-calc-11}.

If \(v\ne0\), write \(w=v_F(v)\). If the field character has its ordinary value on \(\kappa\), the ordinary phase
has exponent \(p(us+A {z_{\rm c}})/(A(1+{z_{\rm c}}))\). The shear exponents are
\(x_1=h\) and \(x_2=[u(u+s)h+nv(s+{z_{\rm c}}(u+s))]/A'\).
Substituting \(vh=s+(u+pv)z_{\rm c}\) gives
\[
 x_1+x_2+\frac{p(us+Az_{\rm c})}{A(1+z_{\rm c})}
 =C(s)+z_{\rm c}D(s)+\frac{p(us+A)z_{\rm c}^2}{A(1+z_{\rm c})},
\]
where
\[
 \begin{aligned}
 C(s)&=\frac{s^2[A(u+p v+s)+p u v(pv+s)]}{v A A'},\\
 D(s)&=\frac{s[A^2+A u s+p u v(pv s+s^2)]}{v A A'}.
 \end{aligned}
\]
Indeed the shear sum is affine in \(z_{\rm c}\) at fixed \(s\).
The remainder has order at least \(2l+1\ge a+1\), since
\(us/A\) is integral also for \({r_J}=1\), when \(u\in T\OO_F\).
On the domain
\(v_F A'={r_J}\), \(v_F D(s)=v_F s-w\) for \(s\ne0\).
For \({r_J}=1\), the leading term \(A^2\) has valuation two
and \(A u s\), \(p u v(pv s+s^2)\) have larger valuation. For
\({r_J}=0\) the numerator's leading coefficient is a unit.

No ordinary hypothesis is needed on \(\kappa\) to perform the next
integration. Factor its exact character as
\(\chi_E(1+s/D_0)\chi_E(1+{z_{\rm c}})^{-1}\). The first factor depends only
on \(s\), and the denominator character already has the ordinary
exponent \(p {z_{\rm c}}\) since \({z_{\rm c}}\in T^l\subset\pp_E^a\). Thus
before imposing any extra condition on \(s\), the shear
plus denominator exponent has slope in \({z_{\rm c}}\) equal to
\(D(s)+p u s/A\) modulo the character. The added term is strictly
deeper than \(D(s)\) since \(p\in T\OO_F\), \(v_F(u)\ge{r_J}\)
and \(w\ge0\). Hence this slope has precisely the valuation
\(v_F s-w\).

If \(w+r\le l\), use coordinates \((s,{z_{\rm c}})\) of Jacobian \(q^w\).
The support has independent \({z_{\rm c}}\in T^l\) and \(s\in T^{w+r}\)
subject to the displayed \(r_2\) condition. Integration in \({z_{\rm c}}\)
forces \(s\in T^{w+a+1-l}\), which implies both prior \(s\)
conditions. In particular \(p v s+s^2\in T^{l+{r_J}}\) and
\(v_E(s/D_0)=2v_F(s)-{r_J}\ge a\). The held field factor
therefore has its exact ordinary value on the surviving subset,
and the preceding ordinary expansion applies. The surviving \(C(s)\) lies in \(T^{a+1}\), since the bracket divided
by \(AA'\) is integral even when \({r_J}=1\) and
\(2v_F s-w\ge a+1\). With \(\vol(\OO_F^2)=q^{a+1}\)
the net \(H\)-integral equals \(q^{a+1+w-(w+a+1-l)-l}=1\).

If \(w+r>l\), then \({r_J}=0\), \(u+pv\) is a unit,
and the coordinates \((h,s)\) range independently in \(T^r,T^l\)
with unit Jacobian. The \(r_2\) condition is automatic there.
Since \({z_{\rm c}}=(s+vh)/(u+pv)\), the slope in \(h\) has valuation
\(v_F s\) for the shear plus the denominator character;
integration forces \(s\in T^{a+1-r}\), again giving
\(v_E(s/D_0)\ge a\) and the ordinary value. At \(h=0\)
the shear is \(nv(pv s+s^2)/[(u+pv)A']\), and the ordinary trace
is \(pnv^2s/[(u+pv)A(1+{z_{\rm c}})]\). Their linear terms cancel and
the rest has valuation at least \(a+1\) on this shell. Again the
\(H\)-integral equals one. If \(v=0\), necessarily \({r_J}=0\):
\(\kappa=1\), \(x_1+x_2=h{z_{\rm c}}/(1+{z_{\rm c}})\), and the \(h\)-integral forces
\({z_{\rm c}}\in T^{a+1-r}\), giving the same volume. The resulting integral retains the complete finite middle Fourier phase in either parity.

At \(b=d_1^{-2}B\), \(B\in U_E^1\), the remaining scalar is
\(\ell_\pi(d_1^{-1})\vartheta_\tau(d_1^{-2})\eta(B)\psi_0(d_1/B)\).
Replacing \(d_1\) with \(d\) is harmless: the scalar changes by
\(\eta(d_1/d)^{-2}=1\), and \(a-J\ge2\) kills the additive change.
The residual integral is \(I_-\) times the same positive volume
as in the original one. Every \(U_E^a\)-cell has that same measure
by right translation within the quadratic type. Thus the
nonzero dual determinant shell, including its Haar Jacobian, gives
\[
 q^{(4a+2J)(1/2-z)}\omega_\pi(T)^a\omega_\tau(T)^{2a}
  \ell_\pi(d)^{-1}\vartheta_\tau(d^2)^{-1}\, I_-/I_+ .
\]
As in the Swan-one proof the local functional equation eliminates
all other determinant shells.

For the arithmetic comparison let \(\psi_D^0=\psi_0\circ\Tr_{D/E}\).
\S\ref{rev-period-calc-11} arithmetic expression, after additive transport on \(D\), is
\(\varphi(T)^a Q^{2a(1/2-z)}\eps_D(z,\varphi,\psi_D^0)\).
The Tate unit sum on \(E\) gives
\(\eps_E(z,\eta,\psi_0)=q^{J(1/2-z)}\eta(d)^{-1} I_-/|I_-|\).
Induction over the unramified quadratic \(D/E\) has multiplier one
since \(\psi_0\) has conductor ideal \(\pp_E^2\). The
unramified quadratic twist has value \((-1)^J\) at \(d\), giving
\(\eps_D(\eta\circ N,\psi_D^0)=(-1)^J\eps_E(\eta,\psi_0)^2\).
The same last-jet critical residue \(d\) works over \(D\) by the
trace of the norm on that digit. Twisting by the tame character
\(\varphi/(\eta\circ N)\) changes the Gauss factor by its inverse
value at \(d\). Hence, since \(I_-=\overline{I_+}\),
\[
 \eps_D(z,\varphi,\psi_D^0)=q^{2J(1/2-z)}
        (-1)^J\varphi(d)^{-1}\,I_-/I_+ .
\]
Theorem~\ref{thm:quadratic-unramified-unit-lift} gives \((-1)^J\varphi(d)^{-1}=\lambda_0(d)^{-1}\vartheta_\tau(d^2)^{-1}\),
which proves the analytic comparison with its phase.

The computation applies equally to separable and inseparable common
quadratic coefficients and uses only the ordinary character
on \(U_E^a\). A matched leading residue that does not admit the same
ordinary coefficient and compact quadratic group is a separate case.
\end{proof}

\subsubsection{The finite quotient in the quartic integrals}
\label{rev-period-calc-15}

For a repeated quartic coefficient, a quadratic test with the same leading
residue leaves a finite quotient of principal units in the integral.
We identify its two integrands with the functions
\(F_+,F_-\) of Definition~\ref{def:quadratic-angular-data}.
The comparison of their normalized sums follows in
Proposition~\ref{rev-period-prop-15}.

\begin{definition}\label{def:period-quartic-angular-data}
Retain the quadratic data of Definition~\ref{def:quadratic-angular-data},
with \(1\le u<a\). Let \(\pi\) have the repeated-coefficient type of
Proposition~\ref{rev-period-prop-11}, and let \(K/F\) be the unramified
quadratic extension. Write \(\lambda_0\) for its interior field character.
Assume
\[
 \lambda_0|_{U_{EK}^1}=\chi_E\circ N_{EK/E},
 \qquad \ell_\pi(Q)=\lambda_0(Q),
\]
and \(\lambda_0|_{F^\times}=\omega_\pi\).
The second equality follows from the principal and scalar alignments
when \(u\) is even; for odd \(u\) it is the prescribed uniformizer
alignment. No principal-character condition is imposed on the test.

In the type basis \((1,X,c\omega,Xc\omega)\) of that section, where
\(c=X+p_X\), put
\[
 \begin{gathered}
 S=\diag(M_X,M_X)+T^aE_{32},\qquad N=g_X(S)/T,\\
 Y=g_Z(S)/T=m+lS+N,\qquad C=M_{(Q')^2}.
 \end{gathered}
\]
Operators used as basis vectors act on the first cyclic vector.
Let \(P'\) be the radical of the lattice chain with weights
\((0,1,u,u+1)\) in \((1,S,Y,SY)\), and set
\(H'_4=1+(P')^a\) and \(H_2=1+P_2^a\), where \(P_2\) is the
radical of the quadratic companion order.
\end{definition}

\begin{lemma}[The projected vector]
\label{lem:period-angular-projection}
Projection of the type Whittaker vector onto
\[
 \alpha(h)=\psi_a(\tr(S(h-I))),\qquad h\in H'_4,
\]
preserves its value \(1\) at the identity. The projected vector has
right eigenvalue \(\ell_\pi(Q)\) under \(Y\).
\end{lemma}
\begin{proof}
The nilpotent basis \((1,S,N,SN)\) is obtained from the type basis by
\(\diag(I,T^{a-1}I)\), and \(N^2=0\).
Its change to \((1,S,Y,SY)\) is
\[
 P=\begin{pmatrix}I&M_Q\\0&V\end{pmatrix},\qquad V=n(w).
\]
Indeed \(S^2=p_XS+n_X+TN\); the second column of the upper block is
\(XQ\), and the lower correction is \(Tl=w\).
Since \(M_Q\) has quadratic chain degree at least \(u\),
both \(P\) and \(P^{-1}\) preserve the declared chain.
The physical weights in the nilpotent basis exceed these weights by
\((0,0,2a-1-u,2a-1-u)\).
The transported left character is
\(\psi_a(n_{12}+Tn_{23}+n_{34})\), which the upper grouping preserves.

The identities
\[
 S^2=p_ZS+n_Z+TY,\qquad
 Y^2=l^2(TY+p_ZS+n_Z)+m^2
\]
show that \(S\) raises the chain by at least one.
More explicitly,
\[
 M_Y=\begin{pmatrix}0&M_{(Q')^2}\\I&J'\end{pmatrix},
 \qquad J'=Tl^2n(p_Z),
\]
and \(J'\) has quadratic degree \(2+4v_F(l)\ge2u\).
Thus \(Y\) raises the chain by at least \(u\).
Its determinant has valuation \(2u\), so these inclusions are
equalities after translation by \(u\). In particular \(Y\) normalizes
\(P'\); the matrix \(C\) translates the quadratic chain by \(2u\).

Upper/lower elimination as in Section~\ref{rev-period-calc-11}, using
the nondecreasing excess of weights, gives the raw value
\(\alpha(h)\) on \(H'_4\). The product error has auxiliary degree
\(2a+1\), so \(\alpha\) is a character there. Its probability
idempotent therefore preserves the value at the identity and gives
this right character globally.

In the type basis put \(D_Q=\diag(M_Q,M_Q)\).
Then \(Y-D_Q\) is strictly lower off-block of degree at least
\(2a-1\). Consequently \(D_Q^{-1}Y-I\) has degree
at least \(2a-1-u\ge a\) and ordinary exponent zero.
The right value of \(Y\) is therefore \(\ell_\pi(Q)\).
It survives projection because \(Y\) normalizes the chain and
commutes with \(S\). For \(u=1\) the excess is
\((0,0,2a-2,2a-2)\), and the relative ordinary error has degree
\(2a-2\), recovering the first noncommon layer.
\end{proof}

\begin{lemma}[The quartic angular integrals]
\label{lem:period-quartic-angular-cells}
For the vector of Lemma~\ref{lem:period-angular-projection}, the original
and dual integrals have cells indexed by
\(U_{E_Z}^{a-u}/U_{E_Z}^a\), with values \(F_+,F_-\), respectively,
after extracting the fixed field actions. The dual column has
self-dual volume \(q^{-u}\). Their quotient in the grouped coordinates is
\begin{equation}\label{eq:period-quartic-angular-quotient}
 q^{u(2z-1)}\ell_\pi(Q)^{-1}\vartheta_\tau((Q')^2)^{-1}
             G_{-,F}/G_{+,F}.
\end{equation}
\end{lemma}
\begin{proof}
The diagonal blocks of \((P')^a\) are \(P_2^a\), and its upper-right
and lower-left blocks are \(P_2^{a+u}\) and \(P_2^{a-u}\).
Comparison of the right upper-block character with the left generic
character, as in Section~\ref{rev-period-calc-7}, gives
\(e_2g-e_2\in e_2P_2^{a-u}\).
On the test support \(N_2E_Z^\times H_2\), the last row of
\(M_{A+BZ}\) is \((B,A+p_ZB)\). The original quotient domain is
therefore \(N_2M_{U_{E_Z}^{a-u}}H_2\).

In the dual integral the first-row lower-block pairing cuts the column
to the last-column lattice of \(P_2^{a+u}\), namely
\[
 \left(T^{\lceil(a+u+1)/2\rceil},
       T^{\lceil(a+u)/2\rceil}\right)^t.
\]
Since \(\vol_{\psi_a}(\OO_F)=q^{(a+1)/2}\) and the two
exponents add to \(a+u+1\), the column has volume \(q^{-u}\);
the right upper-block character is trivial there.
At zero column, pairing with \(Te_2P_2^{a-u}\) gives
\(g^{-1}e_1-Ce_1\in P_2^{a+u}e_1\).
Since \(C\) translates the quadratic chain by \(2u\), the dual
quotient domain is \(N_2M_{U_{E_Z}^{a-u}}H_2C^{-1}\).
The cell evaluations below also prove sufficiency of these conditions.
All cells have the same quotient measure: the unit multipliers
normalize \(H_2\), their left-quotient cells are disjoint by the row test, and right translation by
\(C^{-1}\) preserves quotient measure.

For a representative \(\upsilon=q_Z=A+BZ\), put \(q_X=A+BX\)
and \(\mathsf U_Z=M_{q_Z},\ \mathsf U_X=M_{q_X}\).
Write \(j_{\rm d}=a-u\). The last-column defect between the
two companion matrices has degree \(u+1\), whereas \(B\) has
chain depth at least \(j_{\rm d}-1\); hence
\(\mathsf U_Z\mathsf U_X^{-1}-I\in P_2^a\).
Both diagonal embeddings of \(q_X\) retain the value \(\chi_E(q_X)\).
Before projection they are principal elements of \(\GL_2(\OO_E)\)
with that value. They preserve the auxiliary chain, and their
commutators with \(S\) have degree at least
\(j_{\rm d}+u+1=a+1\): in the nilpotent basis the two diagonal
blocks of \(S\) are \(M_X\), and the only off-diagonal block is
\(TE_{12}\), of relative degree \(u+1\).
Thus they preserve the projector character. The diagonal errors in
\(1+P_2^a\) have ordinary exponent against \(M_X\).

For the original integral the factorization in the nilpotent
basis is
\[
 P\diag(\mathsf U_Z,I)P^{-1}
 =n_+\bigl((I+\mathsf U_Z)M_QV^{-1}\bigr)\diag(\mathsf U_Z,I).
\]
Since \(V^{-1}e_1=e_1\), the upper generic value and
the diagonal ordinary correction give exactly
\eqref{eq:period-angular-original-summand}.
For the dual integral, \eqref{rev-unr-polynomial} gives
\[
 U=P_0(C^{-1})M_Y=\begin{pmatrix}I&J'\\0&I\end{pmatrix}.
\]
We use
\(P_0(\mathsf U_ZC^{-1})M_Y=\diag(I,\mathsf U_Z)U\),
extract the field actions at \(Y^{-1}\) and \(C^{-1}\), and
conjugate by \(P\). Explicitly,
\[
 P\diag(I,\mathsf U_Z)UP^{-1}
 =n_+\bigl((M_Q(I+\mathsf U_Z^{-1})+J'\mathsf U_Z^{-1})V^{-1}\bigr)
    \diag(I,V\mathsf U_ZV^{-1}).
\]
Here \(V^{-1}e_1=e_1\) and
\(V\mathsf U_ZV^{-1}\mathsf U_X^{-1}\in H_2\).
Removing the upper block and applying the lower diagonal ordinary
law yields \eqref{eq:period-angular-dual-summand}; no nilpotent
correction is commuted through the test field.

These values hold on entire \(H_2\)-cells. In the original integral
the two right ordinary laws cancel. In the dual, use
\(P_0(\mathsf U_Z\varkappa C^{-1})
=P_0(\mathsf U_ZC^{-1})\diag(C\varkappa C^{-1},I)\)
and \([C,M_Z]=0\). The left generic values cancel because the
Whittaker characters are inverse. This also covers a vanishing defect
coefficient, with its valuation interpreted as infinity.

Lemma~\ref{lem:quadratic-angular-inversion} gives
\(G_{+,F}\ne0\). The quotient has the column factor \(q^{-u}\), determinant weight
\(|\det C^{-1}|^z=q^{2uz}\), the two displayed field values,
and the ratio of the normalized sums. This proves
\eqref{eq:period-quartic-angular-quotient}. At \(u=1\) the column
is \((T^{\lceil(a+2)/2\rceil},T^{\lceil(a+1)/2\rceil})^t\)
and the quotient is
\[
 q^{2z-1}\ell_\pi(Q)^{-1}\vartheta_\tau((Q')^2)^{-1}G_-/G_+,
\]
where \(G_\pm=q^{-1/2}\sum_{t\in k}F_\pm(t)\).
Lemma~\ref{lem:quadratic-first-angular-layer} gives \(|G_\pm|=1\),
so this original integral is nonzero.
\end{proof}

\subsubsection{Comparison of the normalized angular sums}

Lemma~\ref{lem:period-quartic-angular-cells} gives the quartic integrals,
and Lemma~\ref{lem:period-equal-rank-angular-cells} gives the rank-two
integral over \(K\). We compare their finite sums, retaining the
unramified signs at the two field arguments.

\begin{proposition}[Noncommon ordinary coefficients with the same leading residue]\label{rev-period-prop-15}
In the repeated-coefficient case of
Proposition~\ref{rev-period-prop-11}, let the ramified test have the
source break and leading residue but a distinct ordinary coefficient.
On each noncommon ordinary layer the quartic and interior integrals
have the same normalized angular sum.
\end{proposition}
\begin{proof}
First let \(u=1\). We apply Lemma~\ref{lem:quadratic-first-angular-layer}
and the quartic quotient \eqref{eq:period-quartic-angular-quotient}.

The two field weights are the norm lifts of the principal
characters by hypothesis and Proposition~\ref{prop:tamelabel} in the form
\eqref{eq:quadratic-unramified-type-label}. For \(t\in k_2\), the norm
of the representative \(1+tz_X\) is
\(1+\Tr(t)z_X+N(t)z_X^2\); for the test field it is \(1+\Tr(t)z_Z+N(t)z_Z^2\).
The norm-square term is ordinary. For \(a\ge3\) the denominator correction has field depth \(>2a\); for \(a=2\) its leading scalar \(T^2\)-term has zero quadratic trace.
The additive parts in \(F_-\) are linear plus a square modulo the
character, by the explicit \(F_+\) calculation and its square law.
They commute with residue trace. Consequently the lifted
function is
\[
       F_{-,K}(t)=F_-(\Tr(t))\Psi(\kappa N(t)).
\]
For an explicit sign check write \(\Psi(x)=(-1)^{\Tr_{k/\mathbb F_2}(c_0 x)}\).
Choose \(v\in k_2\) of trace one, so \(d=Nv\) has absolute trace one.
In \(t=x+yv\), \(Nt=x^2+xy+dy^2\). In the normalized lifted sum,
orthogonality over \(x\) forces \(y=(c_0\kappa)^{-1/2}\) and gives
\(-F_-(y)\). In \(G_-^2\) write the two arguments as \(x,x+y\);
the square and polar laws give the same inner sum, with no constant
\(dy^2\), hence \(G_-^2=F_-(y)\). Thus
\(G_{-,K}=-G_-^2=-G_-/G_+\).

The transformed row function has the Fourier volume \(Q_k\) of
\S\ref{rev-period-calc-7}, the shell contributes determinant weight \(Q_k^{3(z-1)}\), and
the sum over \(k_2\) is \(Q_k^{1/2}G_{-,K}\). The rank-two
quotient over \(K\) at \(\psi_{a,K}\) is therefore
\[
 Q_k^{3(z-1/2)}\lambda_0(TQ)^{-1}
       \lambda_{\tau,K}(TQ')^{-1}G_{-,K}.
\]
Here \(v_{E_Z}(TQ')=3\), so \eqref{eq:quadratic-unramified-type-label} gives
\(\lambda_{\tau,K}(TQ')=-\vartheta_\tau((TQ')^2)\). This minus sign
cancels precisely the one just computed; it is not dropped on this
nonunit. The return to \(\psi_K\) multiplies by
\(\omega_{\Pi_0}(T)^{2a}\omega_{\mathrm{BC}_K\tau}(T)^{2a}
Q_k^{4a(1/2-z)}\).
On the quartic side \eqref{rev-unr-integral-transport} and the additive transport multiply the
grouped quotient by
\(\omega_\pi(T)^{2a-1}\omega_\tau(T)^{4a-2}q^{(8a-4)(1/2-z)}\).
Using \(\omega_{\mathrm{BC}_K\tau}(T)=\omega_\tau(T)^2\), the centre
and uniformizer alignments, and the fourth-power induction constant
one, the two answers agree. Their value is
\[
 q^{(8a-6)(1/2-z)}\omega_\pi(T)^{2a-1}\omega_\tau(T)^{4a-2}
  \ell_\pi(Q)^{-1}\vartheta_\tau((Q')^2)^{-1}\,G_-/G_+ .
\]
This proves the comparison for \(u=1\). We now allow \(1\le u<a\),
using the same quotient \eqref{eq:period-quartic-angular-quotient}.

To evaluate the normalized lifted sum \(G_{-,K}\), take the auxiliary
rank-two supercuspidal \(R_X\) over \(F\) with coefficient
\(T^{-a}X\) and field character \(\chi_E\). Its type exists
because \(\chi_E\) has precisely the required ordinary
restriction on \(U_E^a\). For this pair with the same test
\(\tau_Z\), the aforementioned equal-rank calculation over \(F\)
has ordinary original integral \(C_H>0\), and dual normalized sum
exactly \(G_{-,F}\). At \(\psi_a\) its factor is
\eqref{eq:period-equal-rank-local-coefficient}.
The auxiliary pair satisfies
Proposition~\ref{prop:local-quadratic-aligned-coefficients}:
\(a\ge2\), the two leading residues agree and
\(v_E(g_Z(X)/T)=u<a\). These conditions persist over \(K\)
since the type fields are totally ramified and the constant
extension preserves valuations. Normalize the two auxiliary
inputs by unramified twists to be unitary. The angular functions
use only principal units, so this does not affect the sums.
At \(\psi_a\) the auxiliary gamma factor is a nonzero monomial.
In the arithmetic comparison any Euler zeros and poles for
unitary data would be on distinct lines \(\Re z=0,1\).
Hence the tensor has no inertia invariants, also after
unramified restriction. The unit modulus at \(z=1/2\) and
Lemma~\ref{lem:quadratic-angular-inversion} give
\[
 |G_{-,F}|=1,\qquad G_{+,F}=G_{-,F}^{-1}.
\]

Write \(\lambda_X^{\rm aux}\) for the type character of the
restriction of \(R_X\) to \(K\) under the rank-two map.
The two restricted labels in this auxiliary comparison satisfy
\[
 \lambda_X^{\rm aux}(e)=(-1)^u\chi_E(e)^2,\qquad
 \lambda_{\tau,K}(e')=(-1)^u\vartheta_\tau(e')^2,
\]
by \eqref{eq:quadratic-unramified-type-label}, since
\(v_E(e)=v_{E_Z}(e')=u+2\). On principal units
\(\lambda_X^{\rm aux}\) and the actual interior label
\(\lambda_0\) agree by the norm law of
Proposition~\ref{rev-period-prop-11}. Thus the auxiliary
angular sum over \(K\) is exactly \(G_{-,K}\).

Let \(V\) be the tensor of the two auxiliary rank-two
parameters and \(\eta\) the unramified quadratic character.
Induction of the restriction gives \(V\oplus V\eta\).
The induction constant to the fourth power is one.
The exponent at \(\psi_a\) is \(-(u+2)\), so the twist by
\(\eta\) contributes \((-1)^u\), equivalently
\((-1)^{4a-2-u}\) at \(\psi_F\). Therefore
\[
 \gamma(z,V|_{W_K},\psi_{a,K})
       =(-1)^u\gamma(z,V,\psi_a)^2 .
\]
Using the rank-two comparison over both fields in
\eqref{eq:period-equal-rank-local-coefficient}, the two label
signs cancel and the spectral powers agree, giving
\(G_{-,K}=(-1)^uG_{-,F}^2\). This identity of sums holds
for the original inputs, since undoing the unramified twists
does not change either sum.

In the grouped quartic chart the quotient is
\(q^{u(2z-1)}\ell_\pi(Q)^{-1}\vartheta_\tau((Q')^2)^{-1}
G_{-,F}/G_{+,F}\), using the column volume and
\(|\det C^{-1}|=q^{2u}\). On the arithmetic side over \(K\)
it is \((q^2)^{(u+2)(z-1/2)}\lambda_0(e)^{-1}
\lambda_{\tau,K}(e')^{-1}G_{-,K}\). Here the first endpoint
is instead \(\lambda_0(e)=\ell_\pi(TQ)\) by the full
alignment on \(E^\times\) in Proposition~\ref{rev-period-prop-11}.
Only the test carries the sign \((-1)^u\), canceling the
angular sign. Removing \(T\) from both endpoints contributes
\(\omega_\pi(T)^{-1}\omega_\tau(T)^{-2}\).
The return from \(\psi_{a,K}\) contributes
\(\omega_\pi(T)^{2a}\omega_\tau(T)^{4a}q^{8a(1/2-z)}\),
since \(\omega_{\mathrm{BC}_K\tau}(T)=\omega_\tau(T)^2\).
The remaining exponent is \(8a-2(u+2)\), equal to
\(8a-4-2u\) from \eqref{rev-unr-integral-transport}
and the grouped quotient. This gives the common answer
\[
 q^{(8a-4-2u)(1/2-z)}\omega_\pi(T)^{2a-1}\omega_\tau(T)^{4a-2}
     \ell_\pi(Q)^{-1}\vartheta_\tau((Q')^2)^{-1}G_{-,F}^2 .
\]
This completes the noncommon equal-leading layers under the stated
principal and scalar alignments. Common coefficients use \S\ref{rev-period-calc-11}/\S\ref{rev-period-calc-14}.

For the complementary case \(v_E(g_Z(X)/T)\ge a\), let
\(\lambda\) be the transferred test label of
Lemma~\ref{lem:period-common-ordinary-presentation}. By
\eqref{eq:quadratic-unramified-type-label} and the norm calculation
in that lemma the lifted label on \(D=KE\) is
\[
 \lambda_{\tau,K}(z)=(-1)^{v_D z}\lambda(N_{D/E}z).
\]
Now \(\eta=\chi_E\lambda\) is trivial on \(U_E^a\), since the
two ordinary values there coincide and have square one.
By Proposition~\ref{rev-period-prop-11} the product
\(\varphi=\lambda_0\lambda_{\tau,K}\) restricts to
\(\eta\circ N_{D/E}\) on \(U_D^1\), and on \(b\in E^\times\)
its value is \((-1)^{v_E b}\ell_\pi(b)\lambda(b^2)\).
This supplies the sign also at the odd valuation endpoints of
\S\ref{rev-period-calc-14}. In the tame case the residue character
of \(\varphi\) is \(\theta(\eta\circ N_{k_2/k})\) up to
Frobenius by the same proposition, so it remains regular.
These are the required alignments for
\S\ref{rev-period-calc-11} and \S\ref{rev-period-calc-14},
without an isomorphism of the original type fields.
\end{proof}

\subsection{The derived character through the ordinary cutoff}

\subsubsection{The ordinary range of a positive derived character}
\label{rev-period-calc-16}

\begin{proposition}[The angular sum in the ordinary range of the derived character]\label{rev-period-prop-16}
Suppose a rational quadratic companion presents the source ordinary
coefficient and the derived character has Swan conductor \(0<n<a\).
Let a scalar-minimal ramified test have the source break and leading
residue. Write \(v\) for the valuation of its polynomial at the
companion divided by \(T\). For \(1\le v<a\) and
\(a-v\ge\lfloor n/2\rfloor+1\), the quartic and interior angular
integrals yield the same pair factor of Swan conductor \(8a-4-2v\).
\end{proposition}
\begin{proof}
In \S\ref{rev-period-calc-13}
suppose the original rank-two ordinary coefficient admits the repeated
presentation \(x\in E\) and the residual character on \(D_*=KE\)
has positive Swan \(n<a\). Thus \(d=2a+1-n\), \(e=d-2=2a-1-n\).
Write \(Z\) for a scalar-minimal test of equal break and leading residue.
Put \(Q=g_Z(x)/T=m+l x\), \(Q'=m+lZ\) as in \S\ref{rev-period-calc-15}.
Put \(j_{\rm d}=a-v\). On the principal cells the derived character
is trivial for \(j_{\rm d}>n\) and has an ordinary additive formula
throughout \(\lfloor n/2\rfloor+1\le j_{\rm d}\le n\).

\emph{Trivial restriction.} Suppose \(a-v>n\), or equivalently
\begin{equation}\label{rev-period-local-16-1}
1\le v=v_E(Q)\le e-a=a-1-n.
\end{equation}
We use \S\ref{rev-period-calc-13} uniformizer-matched extension. Then the comparison holds with the two endpoint actions and the complete residue sums of Lemma~\ref{lem:period-quartic-angular-cells}, normalized as in Proposition~\ref{rev-period-prop-15}. In particular the Swan is \(8a-4-2v\).

Keep the augmented integral basis of \S\ref{rev-period-calc-13} \((1,X,b,Xb/T^\delta)\), where
\(d=2i+\delta\), \(b=g_*(X)/T^i\), and \(X\) is the rank-two
companion fixed in Proposition~\ref{rev-period-prop-13}. In the
approximant module the \(E\)-split basis replaces the fourth
column by \(xb/T^\delta\), via \(1+P^e\). Denote by \(x_s\) the block
diagonal matrix in the type coordinates having multiplication
blocks for \(x\) in the orientations \((1,x)\) and
\((1,x/T^\delta)\). It differs from multiplication by \(x\)
by this same change of basis. Write
\[
                        S=x_s+T^i E_{32}.
\]
It has the generic subdiagonal \((1,T^i,T^\delta)\),
and differs from multiplication by \(X\) by \(P^{e+1}\).
Since \(e\ge a\), \(T^{-a}S\) gives the ordinary character
on \(1+P^a\). Its characteristic polynomial is \(P_*^2\) and
its first column vector is cyclic. In the columns
\((1,S,N,SN)\), \(N=g_*(S)/T\), it therefore has \emph{precisely}
the nilpotent companion and the simple-root law of \S\ref{rev-period-calc-15}.
Relative to the augmented type coordinates the scaling of
these four columns is \((1,1,T^{i-1},T^{i+\delta-1})\).
Consequently their physical chain weights are \((0,1,e,e+1)\).
The regrouping by \(Y=g_Z(S)/T\), with shifted weights
\((0,1,v,v+1)\), satisfies the lower-triangular transport bound
since the two physical excesses are \(0\) and \(e-v\).

\S\ref{rev-period-calc-13} repeated presentation of the quadratic source gives
\(\lambda_{0,*}=(\chi_E\circ N_{D_*/E})\nu\) on \(D_*^\times\),
where \(\Sw\nu=n\), up to tame and unramified factors
that are retained in \(\lambda_{0,*}\). On \(1+P_B^{a-v}\) the
quartic simple character is \(\chi_E\circ\det_E\): this
subgroup is at depth \(a-v>n\), above both the lower ordinary
cutoff and the conductor of the derived correction. Thus on either
diagonal embedding of \(U_E^{a-v}\) its value is exactly
\(\chi_E({\upsilon})\). In passing from the split basis to the formal
block diagonal, the conjugation error is in \(P^{a-v+e}\).
Its ordinary trace vanishes: replace the coefficient by
\(T^{-a}x\), and expand the conjugating \(1+C\), \(C\in P^e\),
to first order. The linear trace of
\(T^{-a}x({\upsilon}^{-1}C{\upsilon}-C)\) is zero by cyclicity and commutation of
the \(E\)-diagonal multiplier with \(x\), while each quadratic
term is invisible since \(2e\ge2a\). The first-order trace expansion is identical in the second diagonal block, so the formal matrix for \({\upsilon}\) has the required eigenvalue in both blocks.

For the nonunit field translation, in the formal block basis
\(Y-M_Q\) is strictly lower off-block of physical degree at least
\(e\): the cross entry of \(S-x_s\) has degree \(e+1\), both
multiplications by \(x_s\) raise degree by one, and division by \(T\)
loses two. Thus the error after division by \(Q\) lies in \(P^{e-v}
\subset P^a\). Its ordinary trace is zero against the block diagonal
\(x_s\). Using \(x_s\) in that trace in place of \(x\) is legitimate
since their difference is in \(P^{e+1}\). The discrepancy between
the formal matrix and the multiplier \(M_Q\) is the conjugacy by \(1+P^e\);
the same zero linear trace and quadratic bound prove that the
formal matrix has the exact eigenvalue. Finally the \(M_Q\) in \(D_*^\times\) differs relatively by \(1+P_K^e\) from
multiplication by \(m+lX\) in the quartic field. This follows
by the uniformizer comparison \(X-x\in P^{e+1}\) and the valuation
of \(l\). The unit-normalized leading digit of \(m+lX\) is scalar
after multiplication by the unique power of $X^{-1}$ that makes its $D$-valuation zero, since \(v<e\)
and \(m,l\in F\). \S\ref{rev-period-calc-13} distinguished-uniformizer and principal
alignment applies to this element. The \(1+P_K^e\) correction has
the same ordinary character in ranks four over \(F\) and two
over \(K\). Therefore the eigenvalue at \(Y\) is
\(\lambda_{0,*}(Q)\).

The auxiliary chain, both test supports, right ordinary cells,
nilpotent regrouping, column Haar and spectral powers now give
exactly the functions \(F_+,F_-\) of Lemma~\ref{lem:period-quartic-angular-cells}, defined using \(x,Z\) and \(\chi_E,\vartheta_\tau\). The argument in the proof of Proposition~\ref{rev-period-prop-15} shows that both finite sums are nonzero and reciprocal after normalization. In the arithmetic
equal-rank calculation use the common presentation \(x\) for
\(\Pi_0\) over \(K\); its field character on the principal
cells \(U_{D_*}^{a-v}\) is just \(\chi_E\circ N\) by \eqref{rev-period-local-16-1}.
Thus the same finite character comparison and the unramified restriction sign
\((-1)^v\) apply, while the nonunit endpoints on the arithmetic
side remain \(\lambda_{0,*}(TQ)\) and
\(\lambda_{\tau,K}(TQ')\). With the central transports of Proposition~\ref{rev-period-prop-15}, the common
phase and spectral factor are
\[
 q^{(8a-4-2v)(1/2-z)}\omega_\pi(T)^{2a-1}\omega_\tau(T)^{4a-2}
      \lambda_{0,*}(Q)^{-1}\vartheta_\tau((Q')^2)^{-1}G_{-,F}^2.
\]
Here \(G_{-,F}\) is \S\ref{rev-period-calc-15} unit normalized sum for \(x,Z\).

\emph{Nontrivial restriction, including the first digit.}
Let \(\lfloor n/2\rfloor+1\le j_{\rm d}\le n\). Keep the
uniformizer-matched type, synthetic matrix and cyclic chain above.
The support and measure calculations of
Lemma~\ref{lem:period-quartic-angular-cells} still apply. We compute
the changes to the two diagonal actions and to the field endpoint.

In the \(E\)-basis \((1,b)\) of \(D_*\) the derived coefficient is
\(\alpha=T^{i-a}b/x\). Indeed the corestriction sends the companion's
last-column defect to \(T^{-a}(\Delta p+\Delta n/x)\), and \(b\)
as an approximant vector is \(T^{-i}(\Delta n+\Delta p\,x)\).
The matrix of multiplication by \(\alpha\) has diagonal entries
\(0,\Tr_{D_*/E}\alpha\) and upper-right entry \(T^{i-a}N_{D_*/E}(b)/x\).
Since \(2j_{\rm d}>n\), its action on the source diagonal cells
\(q_x=1+x_1\in U_E^{j_{\rm d}}\) leaves the original sum unchanged
and contributes \(\psi_E(\Tr_{D_*/E}(\alpha)x_1)\) to the dual sum.
The added arithmetic weight is \(\psi_{D_*}(\alpha x_1)\) on the
lifted cells, with \(\psi_{D_*}=\psi_E\circ\Tr_{D_*/E}\). All other
ordinary phases are those of \S\ref{rev-period-calc-15}.

Put \(J=e-v=a+j_{\rm d}-1-n\). The useful bounds are
\[
 J-j_{\rm d}=a-1-n\ge0,\qquad
 j_{\rm d}+J-a=2j_{\rm d}-1-n\ge0,\qquad
 2J\ge a,\qquad J\le a-1 .
\]
In the unscaled bottom pair \((b,xb)\) the lower block of \(S\)
is \(T^i E_{12}\). Since \(M_xE_{12}+E_{12}M_x=I+p_*E_{12}\),
the lower block of \(Y=g_Z(S)/T\) is
\(T^{i-1}(I+wE_{12})\), where \(w=p_*+p_Z\).
On removing the field multiplier \(Q\) on the left, the
\(E\)-linear lower unipotent has coefficient \(T^{i-1}/Q\)
and degree \(J\). The remaining strictly lower error has degree
at least \(J+v=e\ge a\), as \(2v_F(w)-1\ge v\), and its
ordinary trace is zero. The lower unipotent has determinant one
and is in the derived ordinary group by \(2J>n\).
The right scalar is therefore
\begin{equation}\label{rev-period-local-16-2}
\lambda_{0,*}(Q)\,
       \psi_E\left(T^{2i-a-1}N(b)/(xQ)\right).
\end{equation}
For the basis change \(1+P^e\) conjugate the product of \(Q\) and
the \(E\)-linear lower factor together; its commutation with \(x\)
kills the linear ordinary trace, and the quadratic error is at
least \(2e\). This gives \eqref{rev-period-local-16-2} also when \(J<a-1\).

The finite sums can be completed on deeper translations while keeping
the entire original sum. If \(u_1\in\pp_{E_Z}^{j_{\rm d}}\) and
\(y_1\in\pp_{E_Z}^J\), the functions of \S\ref{rev-period-calc-15} satisfy
\begin{equation}\label{rev-period-local-16-3}
\frac{F_-(1+u_1+y_1)}{F_-(1+u_1)F_-(1+y_1)}
                 =\psi_a(T\partial_Z(Q' u_1 y_1)).
\end{equation}
The same identity holds after unramified extension to \(K\).
We give the bounds also for \(j_{\rm d}<a/2\).
The two field ratios in this polarization are
ordinary since \({j_{\rm d}}+J\ge a\). For a product of increments in the
two coordinate algebras the difference from transporting coefficients
\(x\mapsto Z\) gains \(v\) chain degrees, since the multiplication
defect for two linear coordinates is \(Tm+wZ\). This remains true
for power series of positive-valuation increments and for inversion
of a unit. On a common coefficient vector \(A+Bx\) the combined
ordinary traces after multiplication by the two uniformizers are
\(wA+w^2B\).

For each degree-\(r\) monomial in the combined trace,
evaluated at increments of depths \(i_1,\ldots,i_r\), the result thus
has \(F\)-valuation at least \((v+1+\sum i_j)/2\): on a mismatched
coefficient vector use the gained \(v\) degrees and multiplication
by a uniformizer before tracing. The additive exponent of \(F_+\)
satisfies the same bound by the explicit expression in \S\ref{rev-period-calc-15}:
its rational part is
\[
 B\left((Tm+wp_*)(1+A)+w n_*B\right)/
       (1+A^2+p_*B(1+A)+n_*B^2)
\]
in the increment \(A+BZ\).
Here \(v_F(A)\ge i/2,\ v_F(B)\ge(i-1)/2\) at input depth \(i\),
and \(v_F(Tm+wp_*)\ge(v+2)/2\),
\(v_F(w)\ge(v+1)/2\). The remaining upper terms are linear.
For \(F_-\) the additional exponent relative to \(F_+\) is
\(T\partial_Z(Q'u_1^2/(1+u_1))\), which satisfies the same bound.
It has additive quadratic term. Any mixed term of degree at least
three with one depth-\(J\) input is invisible because
\(v+1+2{j_{\rm d}}+J=2a+2{j_{\rm d}}-n>2a\).
For increments \(A+BZ,A'+B'Z\) the mixed quadratic terms
of the two ordinary field traces have coefficients
\[
 w,\qquad w^2,\qquad
 p_*n_*+p_*^3+p_Zn_Z+p_Z^3
\]
on \(AA',AB'+A'B,BB'\), respectively, by the relations
\(x^2=p_*x+n_*\) and \(Z^2=p_ZZ+n_Z\).
The rational term above adds just \(Tm+wp_*\) to the middle
coefficient. Thus the three coefficients become
\(w,\,Tm+wp_Z,\,wn_Z+(Tm+wp_Z)p_Z\), up to the error
\(w(Tm+wp_*)BB'\) on the last one.
Indeed \(v_F(w(Tm+wp_*))\ge v+2\), whereas
\(v_F(BB')\ge({j_{\rm d}}+J-2)/2\).
This establishes \eqref{rev-period-local-16-3}.

On deep translations, the norm lift obeys
\begin{equation}\label{rev-period-local-16-4}
F_{-,K}(1+y_1)=F_{-,F}(1+\Tr y_1)
                  \psi_a(T\partial_Z(Q' y_1 y_1^\sigma)).
\end{equation}
To verify it, write \(y_1=u+\omega v_1\), \(u,v_1\) over \(F\),
\(\Tr\omega=1,\ N\omega=d_0\).
The field norms are \(1+v_1+u^2+u v_1+d_0 v_1^2\) in both
coefficient algebras. The norm correction is ordinary at \(2J\ge a\);
all cubic terms in the combined traces vanish by the bound just
proved. The difference of the lifted and ground additive exponents
is the polarization of their quadratic parts on \(u,v_1\);
the linear and square terms commute with trace. The alternating
part of a bilinear form is zero on \((u,u),(v_1,v_1)\).
Combining with the three ordinary norm terms gives exactly the
pairing from \eqref{rev-period-local-16-3} evaluated at \(u^2+u v_1+d_0 v_1^2=y_1y_1^\sigma\).
This proves \eqref{rev-period-local-16-4} on the indicated deep subgroup without asserting
that the sum is quadratic.

Write \(x\alpha=A_0+A_1x\), \(A_i\in K\), and set
\[
              y_1=T^{a-1}(A_0+wA_1+A_1Z)/Q' .
\]
It has degree \(J\). On coefficient vectors the right-hand side of
\eqref{rev-period-local-16-3} for this choice of \(y_1\) is exactly the arithmetic linear
character \(\psi_{D_*}(\alpha x_1)\): the coefficient of the
linear input is \(A_0+p_*A_1\) and that of the constant input is
\(A_1\). On the quartic dual side, residue-field trace changes the linear character by \(\Tr(y_1)\). Translation in
the whole finite sum now multiplies the arithmetic sum by
\(F_{-,K}(1+y_1)^{-1}\), and the analytic dual sum by
\(F_{-,F}(1+\Tr y_1)^{-1}\). The untwisted sums,
including their unramified restriction sign, are those of Proposition~\ref{rev-period-prop-15}.

Finally the extra character in \eqref{rev-period-local-16-4} equals the character in \eqref{rev-period-local-16-2}.
Its exponent is \(T^{a-1}\partial_Z(N(A_0+wA_1+A_1 Z)/Q')\).
The coefficientwise transport from \(E\) to \(E_Z\) is multiplicative
to relative precision \(v\), including for arbitrary nonzero
elements after division. This follows by applying the quadratic
multiplication defect to their constant and linear coordinates
and, for inverses, to their product one. The additional term
\(wA_1\) also has this relative precision. Consequently the last
expression in the character can be replaced by
\(T^{a-1}\partial_x(N(x\alpha)/Q)\): the argument inside
\(\partial\) has field depth \(2a-2n-v\), so the error is of depth
at least \(2a-2n\ge2\), killed by \(\psi_F\partial\).
Since \(x\alpha=T^{i-a}b\), this gives exactly \eqref{rev-period-local-16-2}.
The inverse field action in the analytic factor thus cancels the
precise difference of the two translated finite sums.

In particular, if \(j_{\rm d}=n\) then \(J=a-1\) and the norm
term in \eqref{rev-period-local-16-4} is trivial for \(v\ge2\),
since \(v+2J\ge2a\). For \(v=1\) it is exactly the first-layer
sign \(\Psi(\kappa N_{k_2/k}t)\) for \(y_1=t z_Z\bmod\pp_{E_ZK}^a\)
in the notation of Lemma~\ref{lem:quadratic-first-angular-layer}.
The preceding identity retains this sign even for \(a=2\),
\(n=v=1\), when the first and last digits coincide.

Thus in the formula for the trivial restriction above we retain
\(\lambda_{0,*}(Q)\) and multiply \(G_{-,F}^2\) by
\(F_{-,K}(1+y_1)^{-1}\). The Swan conductor
is \(8a-4-2v\). This includes both parities, all inseparable
quadratic coefficients, and the ordinary boundary \(2{j_{\rm d}}=n+1\).
\end{proof}

\subsubsection{The first nonrational endpoint}
\label{rev-period-calc-17}

\begin{proposition}[The degree-three nonrational endpoint]\label{rev-period-prop-17}
For the positive-derived-Swan type of
Proposition~\ref{rev-period-prop-13}, suppose its first nonrational
defining digit has degree three, and the ramified test is on the first
noncommon layer with matching break and leading residue. The ratio
of the two projected integrals has the arithmetic angular factor,
including the character of the residue torus.
\end{proposition}
\begin{proof}
In particular, at \(d=3\) the residue-digit period has a precise
finite interpretation. In the grouped basis \((1,X,Y,XY)\),
\(Y=g_Z(X)/T\), the middle test quotient consists of
\(U_{E_Z}^{a-1}/U_{E_Z}^a\simeq k\) and \(b=a-1\). The source
operators of \(h_t=\diag(M_{q_Z(t)},I)\), multiplied by
\(\vartheta_\tau(q_Z(t))\), give a linear representation of this additive quotient. Each lies in the approximant degree \(b\) group
times ordinary errors, since the degree-\(b\) multiplier in
these coordinates differs from its \(E\)-lift by degree at least
\(b+1=a\). On \(U_{E_Z}^a\) the two ordinary exponents cancel,
since the top left ordinary matrix in this basis is \(M_Z\).
The resulting mean is a rank-one projector \(P\), a weight space for
one Heisenberg axis. The unipotent Whittaker functional \(L\) is
a weight vector in the dual of a second axis. The dual right
actions are exactly the \(Y^{-1}\)-conjugates of the original
ones: from the companion identity \(P_0(C^{-1})M_Y=U\) and
\([q_Z,C]=0\) one gets
\(U^{-1}\diag(I,q_Z)U=M_Y^{-1}h_t M_Y\).
After extracting the test field scalar, the middle part of
the dual-to-original period is consequently
\(L\Lambda(Y^{-1})v_0/Lv_0\) for \(0\ne v_0\in P\mathcal H\).

For its three axes take \(\omega=\overline{Y/X}\notin k\) and use
the residue basis \((1,\omega)\). Coefficient extraction in this
basis is \(z\mapsto(z+z^q)/\Tr\omega\). Thus, under
\(V\simeq k_2\), the upper and original diagonal axes are
\(k/(\Tr\omega)\) and \(k\omega/(\Tr\omega)\),
and conjugation by \(Y^{-1}\) sends \(k\omega/(\Tr\omega)\) to
\(k\omega^q/(\Tr\omega)\), up to common scalar
normalization. They are pairwise distinct, since \(\omega+\omega^q\ne0\).
In the finite Heisenberg representation the normalized weight
vectors for complementary axes have squared overlap \(1/q\):
translate one weight vector through the other axis; this gives
all \(q\) orthogonal weight lines with the same absolute overlap.
In particular both pairings in this ratio are nonzero. The
absolute value of the ratio also involves the scalar by which the
field operator changes lengths.

For an explicit sum write \(V=L_0\oplus A_0\) for the upper and
original diagonal axes and let \(W_x=W_{L_0}(x_L)W_{A_0}(x_A)\)
be their ordered operators. Normalize the two homomorphic lifts of the axes by
the Whittaker and test weights so \(LW_xv_0=Lv_0\) for every \(x\).
Write \(W_xW_y=c(x,y)W_{x+y}\); the sign \(c(x,y)\) is the commutator of the \(x_A,y_L\) lifts. Put \(S=\Lambda(Y^{-1})\)
and \(SW_x S^{-1}=d(x) W_{\sigma x}\). The conjugation
multiplier \(d(x)\) includes the prescribed field and ordinary
characters. The operators \(W_x\) are unitary of finite order, so
\(|d(x)|=1\). Thus \(S^*S\) commutes with all \(W_x\) and equals
\(r^2I\) for some \(r>0\). On \(\End(\mathcal H)\), conjugation
by \(S\) fixes only the scalar line among the Weyl lines, since
\(\sigma-1\) is invertible. Its trace is therefore
\(1=\tr(S)\tr(S^{-1})=|\tr S|^2/r^2\).
The two complementary-axis overlaps give
\(\lvert LSv_0/Lv_0\rvert=r=|\tr S|\), including an arbitrary
unramified twist. Weyl
expansion gives the following exact identity:
\[
 \frac{LSv_0}{Lv_0}=\frac{\tr S}{q}
       \sum_{x\in V} d(x)c((\sigma-1)x,x)^{-1}.
\]
To verify it, the coefficient of the identity in \(S\) is
\(\tr(S)/q\). Compare the Weyl coefficient at index
\(\sigma x\) in \(S W_x=d(x)W_{\sigma x}S\) to obtain every other
coefficient. The summand is a quadratic refinement by
the cocycle identity and the bilinearity of \(c\). Its sum has
absolute value \(q\) by the preceding trace calculation.
Indeed, for a refinement on \(V\), squaring the absolute value
and summing over differences gives \(|V|\) times the sum of the
refinement on its polar radical. There it is a character, so
\(|V|=q^2\) forces the radical to be zero in this case. The following evaluation identifies the signed sum with the rank-two norm-lifted period over \(k_2\).

For the nonscalar endpoint, take \(d=3\) in \S\ref{rev-period-calc-13}, so the derived level is \(2a-2\) and its
middle grade is \(b=a-1\), \(a\ge2\). Let \(Z\) be any equal-break,
equal-leading test generator. Over \(K\) write the power-basis matrices
as \(X=M_X,Z=M_Z\) with polynomials \(W^2+p_X W+n_X\) and
\(W^2+p_ZW+n_Z\). Set \(m=(n_X+n_Z)/T\in T\OO_K\),
\(l=(p_X+p_Z)/T\in\OO_K^\times\), with
\(\omega=\bar l\notin k\), and put
\[
 Y=m+lX,\quad Y'=m+lZ,\quad B=N_{K E_Z/E_Z}Y',\quad C=M_B.
\]
Here and below a conjugate of a matrix, indicated by a superscript
\(\sigma\), applies the constant-field Frobenius to its entries.
Align the uniformizer and central data as in \S\ref{rev-period-calc-13} and choose the
finite residue-torus extension with omitted character
\(\lambda_0|_{k_2^\times}\), by Lemma~\ref{rev-period-torus}
and Proposition~\ref{rev-period-extraction}.
Then \(\tr\Lambda(Y^{-1}h)=-\Lambda_0(Y^{-1}h)\)
for \(h\in U_D^1(1+P_K^a)\), by the scalar ordinary and principal
restrictions. The minus sign will cancel the rank-two restriction sign.

The grouped basis \((1,X,Y,XY)\) is a basis of the type lattice chain, of weights \((0,1,1,2)\); dividing the last two
vectors by the distinguished uniformizer on the associated graded
gives residue basis \((1,\omega)\) on each grade. The upper character
is \(\psi_a(u_{12}+Tu_{23}+u_{34})\). In this basis the upper-left
ordinary matrix is exactly \(Z\). The \S\ref{rev-period-calc-15} row and column pairings
at valuation one give \(q^{-1}\) as the self-dual column volume,
\(g\in N_2M_{U_{E_Z}^b}H_2\) in the original and
\(g\in N_2M_{U_{E_Z}^b}H_2 C^{-1}\) in the dual. This uses only
the right ordinary law and \(C\) of quadratic valuation two.
The cells of \(H_2=1+P_2^a\) pair with opposite ordinary values.
At zero dual column the upper companion identity
\(P_0(C^{-1})M_Y=U\), \(\psi_N(U)=1\), gives the remaining exact
conjugacy \(U^{-1}\diag(I,{\upsilon})U=M_Y^{-1}
\diag({\upsilon},I)M_Y\) for \({\upsilon}\in E_Z^\times\), since
\(qC=Cq\). The test scalar is \(\vartheta_\tau(B)^{-1}\).

Write \(z= T^{b/2}I\) for even \(b\) and \(z=T^{(b-1)/2}Z\) for
odd \(b\). In grouped coordinates \(h_t=\diag(1+tz,I)\)
for \(t\in k\) belongs to the type: its leading relative
map at grade \(b\) is an \(E\)-linear projection onto the first line,
with all errors already in \(P^a\). The operators
\(\vartheta_\tau(1+tz)\Lambda(h_t)\) give a linear action of the additive group \(k\); on the next grade the two ordinary values
cancel. Write \(P_A\) for its mean and \(P_L\) for the Whittaker
weight projector of the upper relative axis. Both are rank one.
Their two axes are complementary in \(V=M_2(k)/k_2\); translating
a weight vector through the other axis shows
\(\tr(P_A P_L)=1/q\). Take \(v_0\in P_A\mathcal H\)
nonzero, so \(L v_0\ne0\) for the Whittaker functional.
The remaining finite dual/original ratio is therefore
\[
 q\tr(\Lambda(Y^{-1})P_A P_L).
\]

The trace has the following arithmetic parametrization by the
residue variable \(\xi\in k_2\). Physical space is \(K^2\) in the
\((1,X)\)-coordinates, with its two grouped \(F^2\)-blocks
\(F^2\oplus Y F^2\). The matrix \(Y+Y^\sigma\) is invertible over
\(F\): its leading action is multiplication by
\(x\,\Tr_{k_2/k}\omega\) on the graded chain. The
second block of a vector \(s\in K^2\) is therefore
\((Y+Y^\sigma)^{-1}(s+s^\sigma)\). Put
\[
 W=\xi z,\quad q_0=I+(\Tr\xi)z,
 \qquad U_0=q_0^{-1}\big(WY+(WY)^\sigma\big).
\]
Then \(h_{\Tr\xi}n_+(U_0)\) is exactly the
\(F\)-semilinear operator \(1+W+W^\sigma\sigma\) on \(K^2\).
For fixed \(\Tr\xi\) the upper matrix \(U_0\) varies
through the upper relative digit, since \(\Tr\omega\ne0\).
All lifts of the same upper digit give the same operator after
dividing by their Whittaker value. Expanding both probability
projectors, the ratio is exactly
\begin{equation}\label{rev-period-local-17-1}
q^{-1}\sum_{\xi\in k_2}\vartheta_\tau(q_0)
 \psi_a(T[U_0]_{21})
 \tr\Lambda\big(Y^{-1}(1+W+W^\sigma\sigma)\big).
\end{equation}

Conjugate the operator in \eqref{rev-period-local-17-1} by \(1+C_0\sigma\) so that it is
\(K\)-linear. The equation and the resulting \(K\)-linear factor are
\[
 (1+W)C_0+W^\sigma
 =Y C_0 (Y^\sigma)^{-1}(1+W^\sigma+W C_0),\qquad
 Y^{-1}(1+W+W^\sigma C_0^\sigma).
\]
There is a unique solution \(C_0\) of degree at least \(b\). On
every graded pair of the period-two chain the linear operator
\(C\mapsto C+Y C(Y^\sigma)^{-1}\) is identity plus the interchange
of the two components multiplied by \(\omega/\omega^q\); it is
invertible since \(\omega\ne\omega^q\). Successive lifting therefore
solves the equation and its leading \(C_0\) is \(E\)-linear;
consequently \(1+C_0\sigma\in J^1\), all errors past grade \(b\)
being ordinary. Write \(z=tZ_0\), with \(Z_0=I,Z\) in the two
parities. To the precision of the ordinary trace, \(C_0\) can be
replaced in \(W^\sigma C_0^\sigma\) by \(\xi^\sigma t H\), where
\[
 YH+HY^\sigma=Z_0Y^\sigma .
\]
Indeed the remainder in \(C_0\) starts in degree \(2b\); its
contribution and the correction from \((1+W)^{-1}\) start in degree
\(3b\) before multiplication by \(X\).

For \(a\ge3\) this already
gives degree at least \(2a+1\) after multiplication. For \(a=2\)
the degree-four leading products are \(E\)-linear on the graded
chain: every factor in the quadratic lifting equation has this
property and its graded inverse preserves the \(E\)-linear subspace.
Their two diagonal residues therefore agree and the trace vanishes
in characteristic two. This accounts for both cubic corrections.
Since \(1+W\) differs from its \(X\)-field approximation
only by degree \(a\), the conjugate is in the indicated rank-two
type and its trace is
\begin{equation}\label{rev-period-local-17-2}
-\lambda_0(Y)^{-1}\Lambda_0(1+W)\,
 \psi_a\!\left(N\xi\,t^2\Tr_{K/F}
                            \tr(X Z_0 H^\sigma)\right).
\end{equation}

For the Sylvester correction set \(A=Y,\ B_1=Y^\sigma\),
\(p_A=\tr A, n_A=\det A\), and
\(p_{B_1}=\tr B_1, n_{B_1}=\det B_1\),
\(D=n_A+n_{B_1}+(p_A+p_{B_1})A\). Its valuation in the field of
\(X\) is two: its leading constant divided by \(T\) is
\(y(\Tr\omega)^2\). Cayley--Hamilton gives
\(H^\sigma=(B_1 Z_0+Z_0 A+p_{B_1}Z_0) A/D\).
The multiplier \(f=XA/D=f_0+f_1X\) is integral with unit residue
\(\bar f_0=\omega/(\Tr\omega)^2\). For \(Z_0=I\),
replace \(B_1\) by \(m^\sigma+l^\sigma X\) and an error
\(l^\sigma(X^\sigma-X)\) in the trace
\(\tr(f(A+B_1+p_{B_1}))\). The first trace is
\(p_X(l+l^\sigma) f_0\bmod T^2\); the error contributes
\(l^\sigma(p_X+p_X^\sigma) f_0\bmod T^2\) since
\(n_X+n_X^\sigma\in T^2\). Consequently
\[
 \Tr_{K/F}\tr(X H^\sigma)
 \equiv \Tr(l p_X)/\Tr(l)
 =p_Z+T\Tr(l)\pmod{T^2}.
\]
For \(Z_0=Z\), the trace is
\(\tr f[ZB_1 Z+Z^2(A+p_{B_1})]\).
One may replace \(Z\) by \(X\) modulo \(T^3\): terms quadratic
in the degree-two difference have degree at least five, while the
linear error is \(\tr((Z-X)[fX,B_1])\), again of degree
at least five since \(B_1\) agrees with a multiplier in the field of
\(X\) through degree one. Using \(X^2=n_X+p_XX\), the last trace
with an extra \(X\), \(\tr(fX(A+B_1+p_{B_1}))\),
belongs to \(T^2\): both the field term and the trace of the degree-three
nonfield error do. Since \(n_X\equiv n_Z\bmod T^2\), this gives
\[
 \Tr_{K/F}\tr(X Z H^\sigma)
 \equiv n_Z(p_Z+T\Tr(l))\pmod{T^3}.
\]

Since \(v_D(g_Z(X)/T)=1\), Lemma~\ref{lem:period-equal-rank-angular-cells}, applied over \(K\), gives the normalized residue function
\[
 F_K(\xi)=\Lambda_0(1+W)\lambda_{\tau,K}(1+W)
 \psi_{a,K}\!\left(T\left[l+\frac{lA_0+m B_0}{N_Z(A_0+B_0 Z)}
                         \right]\right),
\]
where \(A_0+B_0Z=1+W\). The first factor writes its
\(X\)-field character and the complete ordinary correction
in one term; equivalently use \S\ref{rev-period-calc-15} equality of the two exponents
on representatives with \(A_0=1\) or \(B_0=0\).
On the test field \(\lambda_{\tau,K}(1+W)=\vartheta_\tau(N(1+W))\)
by the lifting law. Relative to \(\vartheta_\tau(q_0)\) the norm
contributes the additional ordinary exponent \(N\xi\,t^2 p_Z\) for \(Z_0=I\), or
\(N\xi\,t^2 n_Zp_Z\) for \(Z_0=Z\). For \(Z_0=Z\) use
\(\Tr(Z^3)=p_Zn_Z+p_Z^3\); the denominator correction
for \(a=2\) has first trace \(\Tr(Z^4)=p_Z^4\) and
the subsequent terms have trace in \(T^3\).

For \(Z_0=I\), expand \([U_0]_{21}=t\Tr(\xi l)/
(1+t\Tr\xi)\) and its arithmetic counterpart
\(\Tr(l\xi t/(1+\xi t))\). After multiplication by
\(T\) their difference is \(N\xi\,t^2 T\Tr(l)\)
modulo \(T^{a+1}\). For \(Z_0=Z\), their respective upper exponents are
\[
 \frac{Tt[\Tr(\xi(m+lp_Z)) +
                  t n_Z(\Tr\xi)\Tr(\xi l)]}
      {N_Z(1+t(\Tr\xi)Z)},
 \quad Tt\Tr\frac{\xi(m+lp_Z)+\xi^2 t n_Z l}
                                      {N_Z(1+\xi t Z)} .
\]
The denominators differ from one by depth at least \(a/2\), and
multiplication by their numerators makes the change trivial. The
difference is \(N\xi\,t^2 T n_Z\Tr(l)\). Together with
\eqref{rev-period-local-17-2} and the norm correction, this proves pointwise that the summand
of \eqref{rev-period-local-17-1} is \(-\lambda_0(Y)^{-1}F_K(\xi)\).

Thus the finite part of the period is exactly
\(-\lambda_0(Y)^{-1}q^{-1}\sum_{\xi\in k_2}F_K(\xi)\).
The determinant weight and column volume give \(q^{2z-1}\) on the
quartic side and its central transport is, by Proposition~\ref{rev-period-prop-15},
\(\omega_\pi(T)^{2a-1}\omega_\tau(T)^{4a-2}q^{(8a-4)(1/2-z)}\).
In the arithmetic equal-rank root the field factors are
\(\lambda_0(TY)^{-1}\lambda_{\tau,K}(TY')^{-1}\) and
\(\lambda_{\tau,K}(TY')=-\omega_\tau(T)^2\vartheta_\tau(B)\):
its quadratic valuation is three. The sign is precisely the trace
sign from \eqref{rev-period-local-17-2}, and the quotient of the two normalizations is one.
The common Swan is \(8a-6\). All equal-break, equal-leading tests in
this entire degree-three defining stratum have the stated comparison.

If the omitted character differs from the aligned one by a residue character \(\nu\) on \(k_2^\times/k^\times\), inserting this residue character in the displayed field action multiplies the quartic answer by \(\nu(\omega)^{-1}\). For \(d=3\), varying the test trace coefficient makes \(\omega\) run through one nonscalar additive coset of \(k\) in \(k_2\). Its \(q\) elements have distinct classes in \(k_2^\times/k^\times\), since proportional elements in that coset have proportional traces and their common trace is nonzero. Together with the identity these exhaust the quotient. Equality for all tests therefore forces the omitted residue character to be trivial.
\end{proof}

\subsubsection{Comparison at the ordinary cutoff}
\label{rev-period-calc-18}

\begin{proposition}[Angular comparison through the first middle digit]\label{rev-period-prop-18}
We use the source type and uniformizer identification of
Proposition~\ref{rev-period-prop-13}. Let \(e=d-2>0\) be the defining
defect of the rational approximation of degree \(d\), and let \(v\)
be the valuation of the test polynomial at that companion divided
by \(T\). For a matching-leading ramified test with \(1\le v<a\),
the angular factors agree if \(2v\le e\), and also if
\(2v=e+1\) and \(v\ge2\).
\end{proposition}
\begin{proof}
To treat matched positive-derived strata through the derived ordinary cutoff,
use the aligned type and matched distinguished uniformizer of \S\ref{rev-period-calc-13}.
Write \(p,n\) for the coefficients of the rational approximant \(x\),
\(p+h,n+g\) for those of the \(X\) over \(K\), and
\(p_Z,n_Z\) for the test. Put
\[
 e=d-2,\quad r_1=2a-1-e,\quad
 w=p+p_Z, M=n+n_Z,\quad v=v_E((M+wx)/T),\quad {j_{\rm d}}=a-v .
\]
Thus the intrinsic defect \((g+hx)/T\) has depth \(e\) and leading
digit outside \(k_F\) after the \S\ref{rev-period-calc-13} normalization. Suppose
\[
              1\le v<a,\qquad 2v\le e ,
\]
equivalently \({j_{\rm d}}\ge\lfloor r_1/2\rfloor+1\).
This includes both types of Section~\ref{rev-period-calc-13} and respects the ordinary
cutoff, including its endpoint. Set
\(Y=g_Z(X)/T\), \(B=\Phi_X(Z)/T^2\), and let \(G_{-,F}\) denote
\S\ref{rev-period-calc-15} unit normalized angular sum for the rational companion \(x\)
with source label \(\chi_E\) and the test \((Z,\vartheta_\tau)\).
The two local factors are
\begin{equation}\label{rev-period-local-18-1}
q^{(8a-4-2v)(1/2-z)}\omega_\pi(T)^{2a-1}\omega_\tau(T)^{4a-2}
       \lambda_0(Y)^{-1}\vartheta_\tau(B)^{-1}G_{-,F}^{2}.
\end{equation}
The displayed endpoints are those of the polynomial, even when
the original source coefficient is not ordinarily repeated.

To form the grouped operator in \(D=K[X]\), use \(N=g_*(X)/T\),
and start with the physical columns \((1,X,N,XN)\) of weights
\((0,1,e,e+1)\), equivalent by scaling to \S\ref{rev-period-calc-13} augmented type basis. For raw calculations use the shifted auxiliary weights
\((0,1,v,v+1)\). In the first pair denote by \(M_x\) the rational
quadratic companion. Write \(N=m_D+l_DX\), where
\(m_D=g/T,l_D=h/T\) are in \(K\). From the two conjugates of this
formula and \(X^2=pX+n+TN\), one obtains
\[
 N^2=c_0+c_1X+(b_0+b_1X)N,\qquad
 b_0=\Tr(m_D)+T N_{K/F}(l_D),\quad
 b_1=\Tr(l_D).
\]
The rational quadratic vector \(c_0+c_1x\) has depth at least
\(2e\); explicitly it is the product of \(m_D+l_Dx\) and its
unramified conjugate. The vector \(b_0+b_1x\) has depth at least
\(e\). Thus the diagonal blocks of multiplication by \(X\) are
\(M_x,M_{x_2}\), where
\[
  p_2=p+H,\quad n_2=n+G+N_h,\quad
  H=\Tr_{K/F}h,\quad G=\Tr_{K/F}g,
                \quad N_h=N_{K/F}h.
\]
Its cross blocks are \(TE_{12}\) below and
\(T M_{c_0+c_1x}E_{12}\) above. Their shifted degrees are
\(v+1\) and at least \(2e+1-v\).
Change to \((1,X,Y,XY)\) by
\[
     P=\begin{pmatrix}I&M_{Q}\\0&V\end{pmatrix},\qquad
 Q=(M+w x)/T,\qquad V=n(w).
\]
Indeed \(Y=N+(M+wX)/T\) on the first vector and the last
lower-column correction is \(wN\). This change preserves the shifted
chain since \(Q\) has degree \(v\).

Multiplication by \(N\) raises the
shifted chain by \(v\), by its first two columns and the estimates for
\(N^2,XN^2\) above. Also \(X\) raises it by one and the polynomial
\((M+wX)/T\) raises it by \(v\). Consequently \(Y\) raises the chain
by \(v\). Its field valuation is \(v<e\); the determinant
valuation is \(2v\), proving translation by precisely \(v\).
Likewise \(B=N_{E_ZK/E_Z}((M+g+(w+h)Z)/T)\) has valuation \(2v\)
and \(C=M_B\) translates the test chain by \(2v\).
The physical excess \((0,0,e-v,e-v)\) is nondecreasing.
Gaussian upper/lower elimination now gives the raw ordinary
law on \(H'_4=1+(P')^a\), with \(P'\) the shifted radical, exactly
as in \S\ref{rev-period-calc-13} and \S\ref{rev-period-calc-15}. Its projection retains value one. Moreover
\(Y/X^v\) has scalar residue: at \(v<e\) the rational term supplies
its complete first digit and \(\overline{X^2/T}\in k_F^\times\).
The distinguished-uniformizer result of \S\ref{rev-period-calc-13} therefore gives the
scalar \(\lambda_0(Y)\) on the projected seed.

The block cuts of \S\ref{rev-period-calc-15} depend only on the ordinary laws and these
chain translations. They yield \(U_{E_Z}^{j_{\rm d}}/U_{E_Z}^a\) in both
integrals, translated by \(C^{-1}\) in the dual, and the column
of self-dual volume \(q^{-v}\). They also follow directly from
the upper-right and lower-left projector blocks \(P_2^{a+v}\) and
\(P_2^{a-v}\), as in \S\ref{rev-period-calc-15}. The row and dual first-column pairings
use the upper-left block \(M_Z\) and the polynomial projection
with \(M_B\) as in \eqref{rev-unr-polynomial}--\eqref{rev-unr-block-trace}.  The surviving cells are computed by the following decomposition.

To compute the diagonal characters and upper phases, write \(q_Z=A+BZ\)
on a cell and \(q_x=A+Bx\). In this paragraph write \(D_1=M_x\),
\(D_2=M_{x_2}\) and \(\mathsf U_Z=M_{q_Z}\). The raw projected value on
\(\diag(M_{q_x},I)\) or
\(\diag(I,M_{q_x})\), before the final grouping by
\(P\), is respectively
\begin{equation}\label{rev-period-local-18-2}
\chi_E(q_x)\,
      \psi_a\big(\tr((D_i-M_x)(M_{q_x}-I))\big).
\end{equation}
Indeed, identify the formal quadratic blocks with the \(E\)-split blocks by \(C_0=1+P^e\), replacing the last power
\(XN\) by \(xN\) after the chain scalings of \S\ref{rev-period-calc-13}. For the split block \(b\), the simple character at depth \({j_{\rm d}}\) is
\(\chi_E(q_x)\psi_a(\tr_F((X-x)(b-I)))\), by
the defining sequence. Its counterpart in the formal model \(C_0 b C_0^{-1}\)
differs by an ordinary factor since \(e+{j_{\rm d}}\ge a\). In that factor's
exponent one may replace the final \(b^{-1}\) by \(I\):
the discarded trace against \(X\) has chain depth at least
\(1+e+2{j_{\rm d}}\ge2a+1\).

The remaining trace of the conjugacy error
combines with the derived trace to give
\(\tr_F((C_0^{-1}XC_0-x)(b-I))\).
This is exactly \eqref{rev-period-local-18-2}, since the two diagonal blocks in the formal
basis are \(D_i\). Finally the two formal multipliers preserve the
shifted ordinary projector. Their increments have degree \({j_{\rm d}}\),
the off-diagonal operator blocks have degree at least \(v+1\),
and \((D_2-M_x)\) has degree at least \(e+1\). Their commutators
with the operator have shifted degree at least \(a+1\). This proves
\eqref{rev-period-local-18-2} also for the projected values. Any extra diagonal \(H_2\) factor
has the trace against the corresponding \(D_i\).

The original regrouping \(P\diag(\mathsf U_Z,I)P^{-1}\) gives
exactly \S\ref{rev-period-calc-15} \(F_+(q_Z)\) for \(x,Z\). In the dual write
\(U=P_0(C^{-1})M_Y=
\left(\begin{smallmatrix}I&J/T\\0&V_0\end{smallmatrix}\right)\).
Here \(V_0=n(H)\) can be nontrivial. After removing the upper
cross block of \(P\diag(I,\mathsf U_Z)UP^{-1}\) on the left,
its lower block is \(V\mathsf U_Z V_0V^{-1}\). Remove \(V_0\) now on the
\emph{left}, giving upper exponent \(H\) and leaving \(V_2\mathsf U_Z V_2^{-1}\),
\(V_2=n(w+H)=n(p_2+p_Z)\). For the cross exponent the needed
21-entry is that of
\(M_Q(I+V_0^{-1}\mathsf U_Z^{-1})+(J/T)V_0^{-1}\mathsf U_Z^{-1}\).
In the division of \(\Phi_X\) by \(g_Z\) as in \eqref{rev-unr-polynomial} one has
\[
 a_{g,1}=H,\qquad a_{g,0}=G+w^2+wH+N_h .
\]
This follows by expanding the two monic factors
\(g_Z+(w+h)W+(M+g)\) and its constant-field conjugate and reducing
\(W^2\) once. Thus after the just retained lower upper-root
contribution the upper exponent is exactly
\[
       (w+H)+\frac{(w+H)A+(M+G+N_h)B}{N_{E_Z/F}(q_Z)} .
\]
This is \S\ref{rev-period-calc-15} dual upper exponent for the rational pair \(x_2,Z\).

The remaining matrix is compared with the formal \(q_x\) via \eqref{rev-period-local-18-2}.
Equivalently use \(q_{x_2}=A+Bx_2\) and assign to its field weight
the two corrections
\begin{equation}\label{rev-period-local-18-3}
L_i=\tr((D_i-M_x)(M_{q_x}-I))+
         \tr(D_i(M_{q_{x_i}}M_{q_x}^{-1}-I)).
\end{equation}
Indeed \(M_{q_{x_i}}M_{q_x}^{-1}-I\in P_2^a\);
the ordinary law is multiplicative on these errors. This establishes
the asserted reduction of the dual exponent to \S\ref{rev-period-calc-15}
dual function with companion \(x_2\) and correction \eqref{rev-period-local-18-3}.
The proof of Lemma~\ref{lem:period-equal-rank-angular-cells}
identifies the upper-plus-ordinary exponent of the dual function with its
equal-rank exponent on every representative: the difference is
\((1+A)B(w_i A+M_iB)^2/(N_i N_Z)\), invisible since
\(v((1+A)B)\ge {j_{\rm d}}\) and \(2v(w_i A+M_i B)\ge v+1\).

The perturbations cancel by the following exact two-by-two identity,
valid both over \(F\) and over \(K\).
Perturb the rational companion \((p,n)\) by \((h',g')\) with
\(v(h')\ge(e+1)/2\), \(v(g')\ge(e+2)/2\). This includes the
\((h,g)\) and rational \((H,G+N_h)\) perturbations.
For this paragraph write \(D=h'A+g'B\), \(L=wA+MB\),
\(N=A^2+pAB+nB^2\), \(N_Z=N+BL\), and \(N_t=N+BD\).
The perturbed equal-rank exponent in the proof of
Lemma~\ref{lem:period-equal-rank-angular-cells}, including \eqref{rev-period-local-18-3}, minus
the original equal-rank exponent for \(x,Z\), is
\begin{equation}\label{rev-period-local-18-4}
D(1+1/N)+p h'B
 +\frac{DB}{N}\left(h'+\frac D{N_t}
                 +L\left(\frac1{N_t}+\frac A{N_Z}\right)\right).
\end{equation}
Indeed \eqref{rev-period-local-18-3}, in these coordinates, is the sum of
\(h'(A-1)+(g'+ph')B\) and
\(B((g'+ph'+h'^2)A+(h'n+h'g')B)/N\).
The two remaining equal-rank exponents are the upper and trace expressions in the proof of
Lemma~\ref{lem:period-equal-rank-angular-cells} with \(w,M,p,n\) replaced by
\(w+h',M+g',p+h',n+g'\), or with the original coefficients.
Substituting \(N_Z=N+BL, N_t=N+BD\) gives \eqref{rev-period-local-18-4}.

Every term in \eqref{rev-period-local-18-4} is invisible. Put \(A=1+A_0\), so
\(v(A_0)\ge {j_{\rm d}}/2\), \(v(B)\ge({j_{\rm d}}-1)/2\).
The first two terms split as
\[
 \frac{D(A_0^2+nB^2)}N+pB(DA/N+h').
\]
The first summand has valuation at least \((e+1)/2+{j_{\rm d}}>a\);
in the other use \(DA+h'N=B(h'(pA+nB)+g'A)\), giving the same
strict bound. In the last term of \eqref{rev-period-local-18-4} the prefactor has valuation
at least \((e+{j_{\rm d}})/2\). The term \(h'+D/N_t\) in parentheses has
valuation at least \((e+{j_{\rm d}}+1)/2\), by using \(N_t+A\).
For the last parenthesis use
\[
 \frac1{N_t}+\frac A{N_Z}=
       \frac{1+A}{N_Z}+\frac{B(L+D)}{N_tN_Z}.
\]
After multiplication by \(L\) its valuation is at least
\((v+{j_{\rm d}}+1)/2\). These bounds give valuation greater than \(a\)
by \(e\ge2v\), \({j_{\rm d}}=a-v\). These valuation bounds remain valid when perturbation coefficients vanish and use the exact characteristic polynomial and last-column character corrections.

For the arithmetic pair over \(K\), the equal-rank shell of Lemma~\ref{lem:period-equal-rank-angular-cells} uses \(e_K=(M+g)+(w+h)X\) of valuation \(v+2\), with the
test-side counterpart \(e'_K=(M+g)+(w+h)Z\). Its domain is
\(U_D^{j_{\rm d}}/U_D^a\), with the same coordinate representatives \(A,B\)
over \(K\), because all these divided centres have first digit
from the rational approximant. The field weight at \(q_X\)
is \((\chi_E\circ N_{D_*/E})(q_x)\) times precisely \eqref{rev-period-local-18-3} for
\(D_i=M_X\). In fact \(q_x\) lies on the fixed approximant torus
at the \S\ref{rev-period-calc-13} derived ordinary depth, where its weight after the
norm character is the trace with \(X-x\). The difference
\(M_{q_X}M_{q_x}^{-1}\) is ordinary in the quadratic type
and gives the second trace in \eqref{rev-period-local-18-3}. Thus \eqref{rev-period-local-18-4} applies once over \(F\)
to the physical dual with \(D_i=M_{x_2}\), and independently over
\(K\) to the arithmetic pair with \(D_i=M_X\). These angular functions
are exactly the unperturbed dual function for \(x,Z\) and its
unramified norm lift; all field actions at the centres have
been kept separately. In particular the original is nonzero
and the unit-normalized Gauss ratio and the K-side normalized sum
are \(G_{-,F}^2\) and \((-1)^vG_{-,F}^2\) by the lower-rank transfer in Proposition~\ref{rev-period-prop-15}.

The real determinant and Fourier volumes are those of \S\ref{rev-period-calc-15}, since
\(Y,C\) translate by \(v,2v\) and the equal-rank centres by
\(v+2\). The \(K\)-lift sign at the test endpoint \(e'_K\)
is \((-1)^v\), canceling the angular sign. Its norm is
\(T^2 B\); the source field centre is \(TY\). The central and additive-character transports in Proposition~\ref{rev-period-prop-15} yield \eqref{rev-period-local-18-1}.
Proposition~\ref{rev-period-extraction} gives the required labels. At \(2v>e\) the residual cells may leave
the derived ordinary subgroup, and \eqref{rev-period-local-18-2} and \eqref{rev-period-local-18-4} do not give the
same reduction. A deeper polynomial coincidence can also change
the shifted column shell.

At the first derived middle digit, suppose in the companion
calculation that \(e=2v-1\), \(v\ge2\), \({j_{\rm d}}=a-v\ge1\);
the derived level is now \(2{j_{\rm d}}\). The endpoint valuations,
their scalar actions and the shifted chain computations above still
hold since \(v<e\). On \(U_E^{j_{\rm d}}\) the two split diagonal actions
now retain the Heisenberg representation. For
\(q_x=1+y\) of first digit \(t\in k_F\) define
\[
 A_i(t)=\frac{\Lambda(\diag_i(M_{q_x}))}
 {\chi_E(q_x)\psi_a(\tr_F((X-x)
                       \diag_i(M_y)))} .
\]
Here \(\diag_i(M_y)\) denotes the increment on the
single indicated block, with zero on the other block. In the
numerator the other block is the identity. We use the \(E\)-splitting. These operators depend only on \(t\), since
increments of depth \({j_{\rm d}}+1\) are ordinary for the derived character,
and the product with a depth-\({j_{\rm d}}\) increment is beyond \(2{j_{\rm d}}\).
We use the corresponding normalized scalar \(R(t)\) on the rank-two type over \(K\), initially for \(t\in k_2\), dividing \(\Lambda_0(M_{q_x})\) by the norm label appearing in the numerator and by the paired derived trace on the fixed torus. This restriction of the type is defined already at depth \({j_{\rm d}}\): comparison with multiplication
in \(D\) has relative error in \(P_K^{{j_{\rm d}}+e}\subset P_K^a\).

For \(t\in k_F\), one has the exact operator identities
\[
                 A_1(t)A_2(t)=R(t)I,\qquad A_1(t)^2=I .
\]
For the product, the two split diagonals commute and their product
is the scalar multiplication by \(q_x\) on the \(E\)-plane.
Its value agrees with \(\Lambda_0(M_{q_x})\), by replacing
\(x\) by \(X\) in this multiplier and using the common principal
field action and the matching ordinary correction.
The two denominators multiply to the normalizing
denominator of \(R(t)\) by trace transitivity. For the square use
\(q_x^2=1+y^2\) in the derived ordinary group. The upper-left
entry of the matrix of the derived coefficient in the splitting
\((1,N)\) is zero: it is multiplication by
\(T^{1-a}N/x\) in \(D_*\), and the leading coefficient is exactly
a multiple of the second basis vector. Thus its ordinary value
on the square of the \emph{first} diagonal has no derived factor.
This proves \(A_2(t)=R(t)A_1(t)\) without choosing a scalar action
on the noncentral Heisenberg quotient.

In passing from the split basis to the power blocks the
basis-change correction is \eqref{rev-period-local-18-2}, now multiplied by \(A_i(t)\). In fact its potentially visible
error when removing \(b^{-1}\) has degree exactly \(2a\) only in
the term \(\tr_F(x[c,b-I](b-I))\), where
\(C_0=1+c\). This trace is zero by cyclicity since \(b\) is
\(E\)-linear and commutes with \(x\); all remaining terms have
strictly larger chain depth. The subgroup at the formal diagonal
still normalizes the shifted projector by its block commutator,
since \(e\ge v\).

Let \(L\) be a Whittaker weight functional and \(v_0\) a
vector in the extended type. Under probability projection,
the remaining coefficients at a diagonal representative are now
\(L(A_i(t)v_0)\). Indeed move the formal diagonal past the
projector using the just verified normalization. For each projector
element its upper/lower decomposition gives its exact upper and
ordinary characters on \emph{any} vector in the type, leaving the
linear functional on the translated type vector. Here \(L\) has
the prescribed upper weight on the intersection with the type
group, so the raw Whittaker coefficient is well defined.
The vector \(v_0\) is arbitrary, even if \(L(v_0)=0\).

The perturbation \eqref{rev-period-local-18-4} contributes one final possible digit. All its
terms still have valuation \(>a\) except
\[
                 h'( (A-1)^2+nB^2)\pmod {T^{a+1}},
\]
coming from \(D((A-1)^2+nB^2)/N\). Indeed the estimates for the
other terms remain strict at \(e=2v-1\), and
\(v(h')\ge v\). Thus its additive phase depends only on the first
residue digit \(t\); replacing this expression by the indicated
leading representatives changes the valuation to \(>a\).
For the arithmetic source over \(K\) its coefficient is \(h\);
for the lower rational block it is \(\Tr_{K/F}h\).
They give the identical character at any \(t\in k_F\).

The undeformed \S\ref{rev-period-calc-15} sum over
\(U_{E_Z}^{j_{\rm d}}/U_{E_Z}^a\), with defect \(v\ge2\), has support on
one first-digit fiber after integration of the last digit.
For a depth-\({j_{\rm d}}\) increment \(b\) and a depth-\(a-1\) increment
\(c\), the surviving polarization of either \(F_+\) or \(F_-\)
is \(\psi_a(T\partial_Z(Qbc))\) with \(Q\) on this test line
meaning \((M+wZ)/T\). The product of their depths enters the
field ordinary subgroup. As in the preceding polarization
calculation, each mixed term of degree at least three has scalar
valuation at least \((v+1+(a-1)+2{j_{\rm d}})/2=a+{j_{\rm d}}/2>a\).
The mixed quadratic coefficient is just the indicated pairing.
On two last digits it is trivial since \(2(a-1)+v\ge2a\),
so the restriction on the last digit is linear, and pairing with
the first digit is nondegenerate by the conductor \(\pp^{2a}\)
of \(\psi_a(T\partial_Z)\). Orthogonality therefore selects a
single \(t_0\in k_F\); inversion preserves that first digit and
so the two signs select the same one. In the norm-lifted sum
over \(k_2\) the last-digit character is its trace pullback.
The rank-one norms' quadratic corrections are ordinary and
their combined trace has depth at least
\((v+1+2(a-1))/2>a\). All additive linear and square parts commute
with trace, so this same \(t_0\in k_F\) is selected there.

Choose \(v_0\) with \(L(A_1(t_0)v_0)\ne0\), possible since
\(A_1(t_0)\) is invertible. The original integral is then nonzero.
The two angular sums on the physical side share this matrix
coefficient. The dual gains \(R(t_0)\) and the perturbation phase
with \(\Tr h\); the arithmetic sum gains exactly
\(R(t_0)\) and the same perturbation phase with \(h\) over \(K\).
Thus the unramified sign and every field, spectral, and measure factor agree by Proposition~\ref{rev-period-prop-15}; the common value is \eqref{rev-period-local-18-1} times \(R(t_0)\) and the displayed localized perturbation phase. The matrix-coefficient formula remains valid at \({j_{\rm d}}=1\). It uses \(v\ge2\): when \(v=e=1\), the last and first digits
coincide and the endpoint can have nonrational normalized residue.
\end{proof}

\subsection{Comparison for rational and nonrational approximations}

\subsubsection{Ramified tests after an ordinary rational approximation}
\label{rev-period-calc-21}

\begin{proposition}[All matching tests after an ordinary rational approximation]\label{rev-period-prop-21}
Suppose the ordinary coefficient of the positive-derived-Swan type in
Proposition~\ref{rev-period-prop-13} admits a rational companion
through the ordinary cutoff, with residual Swan conductor \(0<u<a\).
The quartic pair comparison holds for every ramified test of the
same break and leading residue.
\end{proposition}
\begin{proof}
To construct a repeated cyclic matrix with the required relative character,
use the late presentation of \S\ref{rev-period-calc-13} with residual Swan \(0<u<a\), \(d=2a+1-u\), \(E=F[x]\), \(D_*=EK\), \(x^2+px+n=0\), \(H=1+P^a\), and \(\lambda_*=\Lambda_0|_{D_*^\times}\) in the fixed approximant presentation. For a noncommon test \(Z\) put \(Q=(n+n_Z+(p+p_Z)x)/T\), \(w=v_E(Q)\), \({j_{{\rm d},0}}=a-w\), and \(l=(p+p_Z)/T\). The two type groups in the late branch satisfy
\[
 J=J_BH,\quad J_B=D_*^\times(1+P_B^{\lceil u/2\rceil}),\qquad
 J^1=(U_{D_*}^1(1+P_B^{\lceil u/2\rceil}))H.
\]
This follows by \S\ref{rev-period-calc-13} relative multiplier bound \(d-2\ge a\), also on every field translation. On \(H\) the ordinary law is that for \(T^{-a}M_x\). For every \(c=c_0+c_1x\in E^\times\), its counterpart \(c_X=c_0+c_1X\) in the adjusted field has scalar normalized residue; \S\ref{rev-period-calc-13} aligns its whole action with \(\Lambda_0(c_X)\). Then \(cc_X^{-1}\in(1+P_K^a)\) has the same ordinary value on both sides. Thus the whole action of \(E^\times\) is the matched scalar \(\lambda_*|_{E^\times}\). On \(1+P_B^s\), \(s=\lfloor u/2\rfloor+1\), the type after dividing by \(\chi_E\circ\det_E\) acts by \(\psi_E(\tr_B\alpha(b-I))\), with the ordinary coefficient \(\alpha\in D_*\) of \(\rho\). In particular the residual action is trivial on \(1+P_B^{u+1}\).

Fix integral residue generator \(\omega\in\OO_K\) and write \(\alpha=(\alpha_{ij})\) for multiplication in \((1,\omega)\). Thus \(v_E(\alpha_{21})=-u\). Put \(i=\lfloor d/2\rfloor\), \(\delta=d-2i\), \(\mu=T^{a-i}x\alpha_{21}\), of valuation \(\delta\). In the power-oriented basis \((1,x,\mu\omega,x\mu\omega)\) use the nilpotent companion
\[
               S=M_x+T^i E_{32},\qquad N=(S^2+pS+n)/T .
\]
The four physical weights are \((0,1,\delta,\delta+1)\) and \(S-M_x\) has degree \(d-1\ge a+1\). The upper character is \(\psi_a(n_{12}+T^i n_{23}+n_{34})\). On the upper \(E\)-root \(n_E(t)\) in the \((1,\omega)\)-basis its value is \(\psi_F(T^{i-a}\partial(\mu t))=\psi_E(\alpha_{21}t)\), \(\partial=[x]\), as required. Indeed if an upper unipotent belongs to the simple-character subgroup, its \(B\)-factor modulo \(H\) is such a root: its last row forces the lower-left multiplier to zero and lower-right multiplier to one modulo their depth-\(a\) lattices; the first inverse-column test forces its upper-left multiplier to one there after upper elimination. These are the two split-line multiplier detectors of \S\ref{rev-period-calc-13}. In \(U_{D_*}^1(1+P_B^s)\), an upper root fixes the first vector, forcing its field factor to be in \(U_{D_*}^s\) and its root increment to have depth at least \(s\). Applying the multiplier bounds just proved to $J^1$, followed by the isotropic extension of \S\ref{rev-period-calc-13}, supplies the Whittaker vector at this upper character, normalized at $1$. Its global right law on \(H\) is unchanged.

The physical excess of the nilpotent power basis \((1,S,N,SN)\) over the auxiliary weights \((0,1,w,w+1)\) is \((0,0,d-2-w,d-2-w)\). Indeed its final pair scales by \(T^{i-1}\). This excess is nondecreasing, so the upper/lower elimination and probability projector of \S\ref{rev-period-calc-15} apply. All its polynomial identities hold exactly because \(S\) has polynomial \(P_x^2\). In particular the two quotients consist of \(U_{E_Z}^{{j_{{\rm d},0}}}/U_{E_Z}^a\) at 1 and \(M_{(Q')^2}^{-1}\); the dual column factor is \(q^{-w}\). The left and right ordinary phases of \S\ref{rev-period-calc-15} hold before inserting the two residual diagonal matrix coefficients. More explicitly, if \(D_1(z)=\diag_E(z,1)\), \(D_2(z)=\diag_E(1,z)\), every \(D_i(q_x)\) on these domains normalizes the projector: its commutator with \(S\) has auxiliary degree \(\ge {j_{{\rm d},0}}+w+1=a+1\), by \S\ref{rev-period-calc-15}. Hence those residual coefficients may equally be evaluated on the projected vector. On replacing a cell \({\upsilon}\) by \({\upsilon}h\), with \(h\) sufficiently deep that its lifted diagonal residual action is trivial, the relative summands vary by exactly the derivatives of the unperturbed \(F_{\pm,F}\); this assertion also holds for zero matrix coefficients. The lift of \({\upsilon}h\) and \(q_xh_x\) differ by the field term recorded below, which is ordinary whenever it enters the calculation.

The right source endpoint is \(Y=g_Z(S)/T=M_Q+N+l(S-M_x)\). The nonzero lower-left block of \(N\) is exactly \(T^{i-1}I_2\), since \(M_x E_{12}+E_{12}M_x+pE_{12}=I_2\). The term \(l(S-M_x)/Q\) has physical degree \(\ge d-2\ge a\) and strictly lower block, so its ordinary trace is zero. Accordingly, in the \((1,\omega)\)-coordinates the action of \(Y\) is the matched \(\lambda_*(Q)\) times that of the lower \(E\)-unipotent with increment
\begin{equation*}
z_-=\mu T^{i-1}/Q=x\alpha_{21}T^{a-1}/Q,\quad v_E(z_-)=2a-1-u-w.
\end{equation*}
When \(2u+w\le2a-1\) this depth is \(\ge u\), so its residual action is always the scalar \(\psi_E(\alpha_{12}z_-)\). A right translate by \(D_1(c_x^{-1})\), \(c\in U^{{j_{{\rm d},0}}}\), normalizes both the projector and \(H\). Conjugation of \(z_-\) by this principal diagonal changes its character trivially. Thus this endpoint statement survives all the translations below.

For every noncommon equal-leading layer in the late positive branch,
use \S\ref{rev-period-calc-13} with \(0<u<a\), \(E=F[x], D_*=EK\), and the \(\lambda_*\) on
\(D_*^\times\) obtained by restricting the quadratic type in the fixed ordinary presentation. Set
\(\rho=\lambda_*/(\chi_E\circ N)\). Use the actual restriction
\[
 \Lambda'=(\Lambda|_{J_B})(\chi_E^{-1}\circ\det_E),\qquad
 R=\mathrm{c\!-\!Ind}_{J_B}^{B^\times}\Lambda',
 \qquad B^\times=\GL_2(E).
\]
Its central character is \(\rho|_{E^\times}\). Since \(H\) acts
by scalars and \(J=J_BH\), the restriction is irreducible.

Here is a direct check of intertwining. Put \(j_0=\lceil u/2\rceil\),
\(s_0=\lfloor u/2\rfloor+1\), and \(A=x^u\alpha\), with \(x\)
the chosen uniformizer of \(E\). The residue of \(A\) generates
\(k_2/k\). If a matrix intertwines \(\Lambda'\), it intertwines
the ordinary character on \(1+P_B^{s_0}\). Modulo the centre
write it as \(k_1\diag(x^t,1)k_2'\), where \(t\ge0\) and
\(k_1,k_2'\in\GL_2(\OO_E)\).
For \(t>0\) the elements
\[
 (k_2')^{-1}(1+x^u bE_{12})k_2',\qquad b\in\OO_E,
\]
are conjugated into \(1+P_B^{u+1}\). Yet their ordinary character
is nontrivial as \(b\) varies, because the reduction of
\(k_2'A(k_2')^{-1}\) has nonzero lower-left entry by irreducibility.
Thus \(t=0\). For an integral unit \(g\), trace duality with
conductor ideal \(\pp_E\) forces
\(gAg^{-1}\equiv A\pmod{P_B^{j_0}},\ j_0=u+1-s_0\).
The centralizer modulo this ideal is the multiplication algebra
\(\OO_{D_*}/\pp_{D_*}^{j_0}\), since \(1,A\) form an integral
basis and a commuting operator is determined by its value at \(1\).
Hence \(g\in J_B\). The compact induction criterion now gives
irreducibility and supercuspidality of \(R\), after an unramified
unitarization if needed.

Write \(\delta_{\rm ur}=\unr_{D_*}(-1)\).
For the scalar functional equations we use the equality of the
standard factors of \(R\) and \(\Ind_{D_*/E}(\rho\delta_{\rm ur})\)
after every character twist. We prove this directly at the end
of the proof using only the restricted type and the scalar
functional equations. For the common ordinary kernel
\(\psi_E(y)=\psi_F([x](xy))\) its residual Whittaker character is
\(\psi_B(t)=\psi_E(\alpha_{21}t)\) in the \((1,\omega)\) splitting fixed in \S\ref{rev-period-calc-13}.

For an equal-leading ramified test put \(m=(n_x+n_Z)/T\), \(l=(p_x+p_Z)/T\), \(Q=m+lx\), \(Q'=m+lZ\), and suppose \(1\le w=v_E(Q)<a\). Write \({j_{{\rm d},0}}=a-w\), \(N=2a-1-w\), \(z_0=xT^{a-1}/Q\) and \(v_0=\alpha_{21}z_0\). Thus \(v_E(z_0)=N\), \(v_E(v_0)=N-u\ge1\). We use the repeated nilpotent companion and upper character constructed above: for \(d=2a+1-u\), \(i=\lfloor d/2\rfloor\), use \((1,x,\mu\omega,x\mu\omega)\), \(\mu=T^{a-i}x\alpha_{21}\), \(S=M_x+T^i E_{32}\). The source factor \(Y=g_Z(S)/T\) is \(M_Q\, n_{-,E}(v_0)\) up to a strictly lower physical ordinary factor of trace zero, where \(n_{-,E}(v)=\left(\begin{smallmatrix}1&0\\v&1\end{smallmatrix}\right)\) in the unscaled \((1,\omega)\)-basis. This follows from \(P_x(S)/T\) having lower block exactly \(T^{i-1}I\), and the relative term \(l(S-M_x)/Q\) having degree at least \(d-2\ge a\). The lower root here need not act by a scalar.

For precision about realization of the period, the split-flag identity is \(B^\times\cap N_4 H=N_B
(H\cap B^\times)\). Indeed for \(b=nh\) its last row forces its lower-left multiplier into its
depth-\(a\) lattice and its lower-right multiplier into \(1+\pp_E^a\). The first inverse-column test
gives \(b_{22}/\det b\in1+\pp_E^a\). Left upper \(E\)-elimination proves the identity, also when the
second split generator has weight one. Since \(J_B\) normalizes \(H\), the preceding first-column and last-row multiplier test, applied inside $B^\times$, gives
\(B^\times\cap N_4J=N_B J_B\). Thus the quartic Whittaker function on \(B^\times\) is exactly
\(\chi_E\circ\det_E\) times a Whittaker function \(W\) on \(R\), with the specified upper
character, by compact induction with the same weight functional.

The projected values needed here are still its matrix coefficients. Each product \(g\) of the
applicable diagonals \(D_1({\upsilon})=\diag_E({\upsilon},1)\),
\(D_2({\upsilon})=\diag_E(1,{\upsilon})\), \({\upsilon}\in U_E^{{j_{{\rm d},0}}}\), and \(Y^{\pm1}\)
normalizes the shifted projector: the diagonal commutator with \(S\) has degree \({j_{{\rm d},0}}+w+1=a+1\), and
\(Y\) commutes with \(S\) and translates the shifted chain by \(w\), as in \S\ref{rev-period-calc-15}.
Also \(g\) preserves the type chain up to translation and normalizes its ordinary character since it
is an \(E\)-scalar times \(\GL_2(\OO_E)H\). The \(E\)-linear factors commute with \(\gamma\) and
conjugation by \(H\) changes \(\gamma\) by degree at least \(a-(2a-1)\), invisible on \(P^a\). Move the
projector to the left of \(g\) and perform the upper/lower elimination; the lower factor
conjugates through \(g\) into \(H\) with its identical ordinary value. This proves equality of projected
and raw values on these products, including their zeros. Right translations by \(D_1(c^{-1})\), \(c\in
U_E^{{j_{{\rm d},0}}}\), obey the same rules.

To determine the scalar character on the remaining variable, set \(V=n(p_x+p_Z)\) in the two-dimensional power coordinates and define on \(U_E^{{j_{{\rm d},0}}}\)
\[
      \theta({\upsilon})=\chi_E({\upsilon})\,\Lambda_\tau(V^{-1}M_{\upsilon}V).
\]
The matrix in this formula differs from its coefficient lift to the test field relatively by \(P_2^a\); hence the test type is defined, and the entire restriction is multiplicative. We apply the displayed definition after base change from \(E\) to \(K\), pulling both scalar and test field characters back by the norm. Its test factor is then the norm lift of the displayed test factor. Indeed decompose \(j=V^{-1}M_{\upsilon}V=M_{q_Z}h\) with \(h\in H_{2,K}\), and apply the laws to \(jj^\sigma=V^{-1}M_{N\upsilon}V\). The test field contribution is the norm; the two ordinary increments give the trace of the ordinary exponent over \(K\). Conjugation by \(q_Z^\sigma\) fixes the ordinary coefficient, and the cross degree \(2a\) is invisible. This proves the assertion on all these units, with the unramified restriction sign trivial there.

We use \({\upsilon}\) for the variable in \(U_E^{{j_{{\rm d},0}}}/U_E^a\), with its coefficient lift to the test field where required. \S\ref{rev-period-calc-15} arithmetic expression for \(F_-\) is now exactly
\[
       F_-({\upsilon})=\theta({\upsilon})\psi_E((1+{\upsilon}^{-1})/z_0).
\]
Indeed its ordinary test trace combines with the test field value into the displayed \(\Lambda_\tau\); the upper phase is \(\psi_a(T\partial_x(Q(1+{\upsilon}^{-1})))\). The proof of Lemma~\ref{lem:period-equal-rank-angular-cells}
identifies the two exponents modulo the character on every cell.
Lemma~\ref{lem:quadratic-angular-inversion} gives \(F_+({\upsilon})=\theta({\upsilon})\psi_E((1+{\upsilon})/z_0)\). The coefficient lift of an inverse differs from the inverse by a relative field unit of depth \(\ge 2{j_{{\rm d},0}}+w=a+{j_{{\rm d},0}}\), which is invisible in both evaluations since \(v_E(z_0)=a+{j_{{\rm d},0}}-1\) and \(F_\pm\) are constant on \(U_E^a\). In particular \(\theta(1+r)=\psi_E(r/z_0)\) for \(r\in\pp_E^a\). Extend \(\theta\) arbitrarily to \(E^\times\); it has Swan \(N\) because \(N\ge a\).

Remove the field endpoints \(\lambda_*(Q)^{-1}\), \(\vartheta_\tau((Q')^2)^{-1}\), and keep \S\ref{rev-period-calc-15} column volume and determinant powers. Its original quotient now has residual integral
\[
   I_+=\int_{U_E^{{j_{{\rm d},0}}}}\theta({\upsilon})\psi_E((1+{\upsilon})/z_0)W(D_1({\upsilon}))\,d^\times {\upsilon},
\]
and its dual has
\[
   I_-=\int_{U_E^{{j_{{\rm d},0}}}}\theta({\upsilon})\psi_E((1+{\upsilon}^{-1})/z_0)
                   W(D_2({\upsilon})n_-(v_0))\,d^\times {\upsilon} .
\]
Both have the same Haar normalization. These formulas follow by \S\ref{rev-period-calc-15} exact two block eliminations, keeping the right action of \(Y^{-1}\) in the dual; the residual factor remaining after its matched \(E\)-central value is precisely the lower root above (its inverse equals itself). The diagonal matrix coefficients previously equal to one in the repeated type are now exactly those of \(R\). On the arithmetic side the normalized remaining sum is
\[
 G_{-,K}(\rho)=q^{-w}\sum_{{\upsilon}\in U_{D_*}^{{j_{{\rm d},0}}}/U_{D_*}^a}
       \rho({\upsilon})(\theta\circ N)({\upsilon})
       (\psi_E\circ\Tr)((1+{\upsilon}^{-1})/z_0),
\]
with the unramified restriction sign at \(TQ'\) retained separately.

Let \(W'\) be the right translate of \(W\) by \(n(1/v_0)\), and \(w_2\) the two-dimensional Weyl matrix. Bruhat elimination gives the exact identity
\[
 D_2({\upsilon})n_-(v_0)=n(1/({\upsilon}v_0))\,(1/v_0)I\cdot D_2({\upsilon}v_0^2)w_2 n(1/v_0).
\]
Its left phase is \(\psi_E(1/(\upsilon z_0))\), canceling the dual additive term. The original term is \(\psi_B({\upsilon}/v_0)\), exactly the same right translate at \(D_1({\upsilon})\). The common \(\psi_E(1/z_0)\) cancels. Thus whenever \(I_+\ne0\), \(I_-/I_+\) is \(\omega_R(v_0)^{-1}\theta(v_0)^{-2}\) times the ratio of the ordinary rank-two standard integrals of \(W'\) at \(D_2({\upsilon})w_2\) on \(v_0^2 U_E^{{j_{{\rm d},0}}}\) and at \(D_1({\upsilon})\) on \(U_E^{{j_{{\rm d},0}}}\), both against \(\theta({\upsilon})\) at the central point.

The \(\GL_2\times\GL_1\) local functional equation restricts to these two cosets. On \(D_*\) the Tate character is \(\rho\delta_{\rm ur}(\theta\circ N)\) with additive character \(\psi_B\circ\Tr\), of conductor ideal \(\pp_{D_*}^{u+1}\). Its Tate mass is on \(v_0^{-1}U_{D_*}^{{j_{{\rm d},0}}}\): on \(U_{D_*}^a\), the ordinary \(\theta\)-coefficient is \(1/z_0\) after norm pullback, the quadratic norm error being of depth \(2a>N\); \(\rho\) is trivial there. The Haar average in this subgroup selects precisely that coset, since \(N+1-a={j_{{\rm d},0}}\). Consequently for every character \(\eta\) trivial on \(U_E^{{j_{{\rm d},0}}}\), including unramified characters, twisting the rank-two epsilon by \(\eta\) multiplies it by \(\eta(v_0^2)\). The Euler factors are one. Write \(h=j_{{\rm d},0}\) and take \(b\in E^\times/U_E^h\).
Let \(A_b,B_b\) be the central integrals just described over the
coset \(b\), with integrands \(W'(D_1(t))\theta(t)\) and
\(W'(D_2(t)w_2)\theta(t)\), respectively. In the dual integral
invert the variable, using \(w_2D_1(t)=D_2(t)w_2\). Thus the
functional equation for \(\theta\eta\) reads
\[
 \sum_b\eta(b) B_b
 =\eps_E(1/2,R\theta,\psi_B)
            \sum_b\eta(v_0^2 b) A_b .
\]
Both sums are finite by supercuspidality. Comparing Laurent
coefficients in the unramified twist and then inverting the finite
unit characters gives \(B_{v_0^2}=\eps_E(1/2,R\theta,\psi_B) A_1\),
including when \(A_1=0\).

For nonvanishing take \(W(1)=1\) and project the inducing
vector onto the right \(\psi_B\)-weight of
\(n_E(\pp_E^{j_0})\), \(j_0=\lceil u/2\rceil\).
This preserves the value at 1 by left equivariance. A nonzero
value at \(D_1(t)\), \(t\in\OO_E^\times\), requires
\(\psi_E(\alpha_{21}(t-1)y)=1\) for all \(y\in\pp_E^{j_0}\)
by commuting the upper root through the diagonal. Hence
\(t\in U_E^{u+1-j_0}=U_E^{s_0}\), in both parities. On this
subgroup the ordinary character gives precisely
\(\psi_E(\alpha_{11}(t-1))\). Extend it to a character \(\xi\)
of \(E^\times\), necessarily trivial on \(U_E^{u+1}\).

Take representatives \(c\) of \(U_E^h/U_E^{\max(h,s_0)}\).
Use the actual quartic right translate by \(D_1(c^{-1})\)
multiplied by \(\chi_E(c)\) to undo its determinant factor.
Indeed \(D_1(c^{-1})\) need not belong to \(J_B\). It normalizes
the projector with its character as proved above, so both row
and column cuts still hold. Moving the projector past the
whole product, with this translate last, gives precisely the
residual function \(W(\,\cdot\,D_1(c^{-1}))\) in both integrals.
In particular no commutation past \(n_-(v_0)\) is required.
Weight these normalized translates by \(\xi(c)\).
On $U_E^h$ their sum has restriction $\xi(\upsilon)$, since exactly
one coset contains $\upsilon$ and its translate has value
$\xi(\upsilon/c)$. This gives the full centred rank-one Tate
integral of $\theta\xi$ at $1/z_0$. Indeed under
$\upsilon\mapsto\upsilon(1+y)$ with $y\in\pp_E^a$ the integrand on
$\OO_E^\times$ changes by $\psi_E((1+\upsilon)y/z_0)$, since $u<a$.
Averaging in $y$ cuts the units to $U_E^{N+1-a}=U_E^h$.
The full integral is nonzero by the Tate formula at Swan $N$. Therefore at least one of those original integrals is nonzero.

Finally the unramified quadratic induction constant at \(\psi_B\) is \((-1)^{u+1}\). The residual rectifier \(\delta_{\rm ur}\) contributes \((-1)^{v_E(v_0)}=(-1)^{N-u}\), so their product is \((-1)^w\). Inverting the Tate unit variable leaves the factor \(\rho(v_0)\theta(v_0)^2 G_{-,K}(\rho)\); the apparent extra constant from \(1/z_0\in E\) has additive value one after the degree-two trace. Since \(\omega_R=\rho|_{E^\times}\), all scalar and uniformizer factors in \(I_-/I_+\) give
\[
                     I_-/I_+=(-1)^w G_{-,K}(\rho).
\]
Together with the exterior factors in Proposition~\ref{rev-period-prop-15} this proves
\[
 q^{(8a-4-2w)(1/2-z)}\omega_\pi(T)^{2a-1}\omega_\tau(T)^{4a-2}
 \lambda_*(Q)^{-1}\vartheta_\tau((Q')^2)^{-1}(-1)^w G_{-,K}(\rho)
\]
for every \(1\le w<a\) in the late positive branch under the indicated residual rank-two normalization. The deeper common-ordinary tests use a different chart. No rank-four induction or base-change comparison enters.

For a common ordinary test, use the late positive-derived data of \S\ref{rev-period-calc-13} with \(1\le u<a\) and
re-present the test in the common field \(E=F[x]\) with coefficient
\(T^{-a}M_x\). Write \(D=EK\), \(\lambda_*\) for the rank-two
label on \(D^\times\), and \(\rho=\lambda_*/(\chi_E\circ N_{D/E})\).
Put \(j_0=\lceil u/2\rceil\), \(s_0=\lfloor u/2\rfloor+1\),
\(\eta=\chi_E\vartheta_\tau\). Suppose \(\Sw_E\eta\le u\),
including tame \(\eta\). On \(1+\pp_E^{s_0}\) it is
\(\psi_E(A_\eta y)\) at \(1+y\), for some \(v_E(A_\eta)\ge-u\),
since \(2s_0>u\). For the fixed ordinary coefficient \(\alpha\in D\)
of \(\rho\), with nonscalar leading residue, choose \(e\in E\) of
valuation \(-u\) and use the \(E\)-basis \((1,\gamma)\) with
\(\gamma=(\alpha+A_\eta)/e\). Its residue lies outside \(k\)
and the multiplication matrix of \(\alpha\) has \(\alpha_{11}=A_\eta\),
\(\alpha_{21}=e\). The fixed approximant module may use any such
basis, since its change is in \(\GL_2(\OO_E)\).

Put \(d=2a+1-u=2i+\delta\), \(\delta\in\{0,1\}\),
\(\mu=T^{a-i}x e\), \(v_E\mu=\delta\). We use the nilpotent companion
basis \((1,x,\mu\gamma,x\mu\gamma)\) and its Whittaker
functional as in the late localization proof. In particular its
upper weights are \((1,T^i,1)\) for \(\psi_a\). On the relative
upper unipotent it has character
\[
 \psi_{\rm rel}(y)=\psi_a(T^i\partial(\mu y))
  =\psi_0(T^{i-a}\mu y),\qquad
 \psi_0(y)=\psi_F(\partial y),\quad \partial=[x].
\]
Its conductor ideal is \(\pp_E^{u+1}\), since \(\psi_0\)
has conductor ideal \(\pp_E^2\) and
\(v_E(T^{i-a}\mu)=1-u\).

The raw quartic Whittaker function restricts on \(G_B=\GL_2(E)\)
to the Whittaker function \(W_B\) of
\(\pi_B=\mathrm{c\!-\!Ind}_{J_B}^{G_B}(\Lambda|_{J_B})\), with this
same relative generic character. To see the support, move any
\(J_B\)-factor to the right in \(N_4J_BH\). If \(g\in G_B\cap N_4H\),
its last row equals that of an \(H\)-element. By the split-line
lattice detector in \S\ref{rev-period-calc-13} its bottom \(E\)-row is \((0,1)\) modulo
its degree-\(a\) relative row lattices. One can therefore right
multiply by \(H\cap G_B=1+P_B^a\) to make that bottom row exactly
\((0,1)\): take the error row as the lower row of an element of
\(1+P_B^a\). Delete the remaining upper off-diagonal entry by a
left \(E\)-unipotent, which is also in \(N_4\). What remains is
\(\diag_E(v,1)\in N_4H\). Its upper-left quadratic
block belongs to \(N_2(1+P_2^a)\), because the zero lower-left
block makes the lower-left block of its right \(H\)-factor zero.
The bottom row of \(M_v\) then forces \(v\in U_E^a\). This proves
\(G_B\cap N_4J=N_EJ_B\). On that support the relative unipotent
and type laws agree; hence the restriction assertion. The
residue Heisenberg representation on \(J_B\) is the one of the
relative unramified quadratic simple type; the group \(H\) acts
by scalars, so irreducibility on the relative group follows from
irreducibility of the type.

The original quartic integral can now be taken on the test support
\(N_2 E^\times H_2\), \(H_2=1+P_2^a\), in the variables \(M_b{\varkappa}\).
The two ordinary characters of \({\varkappa}\) cancel. The entire
remaining expression is a positive constant times
\[
 \int_{E^\times} W_B(\diag(b,1))\vartheta_\tau(b)
                                      |b|_E^{z-1}\,d^\times b .
\]
Indeed \(N_2\cap E^\times H_2=N_2\cap H_2\) by its bottom row,
and all the cells labeled by \(E^\times/U_E^a\) have the same
quotient measure by right translation and normality of \(H_2\).
On those same cells the product is constant. The bound from
\S\ref{rev-period-calc-13}, or the bottom-row test in the relative type, gives
\(b\in U_E^{j_0}\) for a nonzero relative value at \(\diag(b,1)\).
On \(U_E^{s_0}\) the diagonal scalar times \(\vartheta_\tau(b)\)
is one: its ordinary exponent after removing \(\chi_E\) is
\(\psi_E(\alpha_{11}(b-1))\), and its test product contributes the
same order-two character.

If \(u\) is odd this is the entire group.
If \(u\) is even, the mean of
\(\Lambda(\diag_E(b,1))\vartheta_\tau(b)\) on the
remaining digit is a rank-one Heisenberg weight projector. Its
axis is complementary to the upper Whittaker axis: a matrix
supported on those two upper triangular entries cannot be a
field multiplier modulo scalars unless its two coefficients vanish,
since non-scalar field multipliers have nonzero lower-left entry.
The two normalized weight lines have squared overlap \(1/q\).
We use a nonzero vector in the range of that projector. This gives
a nonzero original integral supported on units, independent of
its determinant power. This choice of basis and vector preserves
the characters.

In the dual write the argument as \(P_0(g)n_+(v e_2)\), with
\(v=(v_0,v_1)^t\). For right lower-block \(n_-(L)\) with
\(e_2 L=0\) the ordinary character is trivial and its left
conjugate's exponent is \(\psi_a((Lv)_1)\). The first row of
\(L\) lies in
\((T^{\lceil(a-\delta)/2\rceil},T^{\lceil(a+1-\delta)/2\rceil})\).
Annihilation cuts \(v\) to
\((T^{\lceil(a+\delta+1)/2\rceil},T^{\lceil(a+\delta)/2\rceil})\),
precisely the last column of the upper off-block relative
lattice. There \(n_+\) acts trivially. The self-dual column volume
is \(q^{-\delta}\) since the exponent sum of the two bounds is
\(a+\delta+1\), and the self-dual measure gives \(\OO_F^2\)
volume \(q^{a+1}\). No other probability or column measure
intervenes. Again the ordinary \({\varkappa}\)-weights cancel on the test
cells. At zero column, the relative matrix is
\[
 \begin{pmatrix}0&\mu^{-1}\\\mu b&0\end{pmatrix}
       =\mu^{-1} P_{0,E}(\mu^2 b),\qquad
 P_{0,E}(c)=\begin{pmatrix}0&1\\c&0\end{pmatrix}.
\]
Change \(c=\mu^2 b\) by multiplicative Haar invariance. Thus the
dual/original quotient in this chart is
\[
 q^{2\delta(z-1/2)}\omega_B(\mu)^{-1}\vartheta_\tau(\mu)^{-2}
              \eps_E(z+1/2,\pi_B\otimes\vartheta_\tau,\psi_{\rm rel}).
\]
Indeed the original is supported on \(|b|_E=1\) and can use the
same weight \(|b|_E^z\) as the dual after this change. Those are
exactly the two equal determinant weights in the \(2\times1\)
functional equation at \(z+1/2\), in characteristic two.
The quotient Haar constant from the test is identical in both
integrals. The relative Euler factors are one for the supercuspidal pair with
a character, so its gamma equals its epsilon factor.

For this and the next shell we use just the scalar factor identity
proved at the end of the argument. Put \(j=\Sw_E\eta\),
\(r=\max(u,j)\), \(c=T^{i-a}\mu\), and
\(\varphi=\lambda_*\lambda_{\tau,K}\).
By \eqref{eq:quadratic-unramified-type-label},
\(\lambda_{\tau,K}=(\vartheta_\tau\circ N_{D/E})\unr_D(-1)\).
The Swan conductor of \(\varphi\) is \(r\), since the leading
digit of \(\rho\) is nonscalar over \(k\), even when \(j=u\).
The relative standard factor is that of \(\Ind_{D/E}\varphi\).
At \(\psi_{\rm rel}=\psi_0(c\,\cdot)\) the unramified quadratic
induction constant is \((-1)^{u+1}\), cancelling the sign
\((-1)^{1-u}\) in \(\varphi(c)\) since \(v_E(c)=1-u\).
Its net exponent is \(2+2r-2(u+1)=2(r-u)\). Hence
\[
 \eps_E(z,\pi_B\vartheta_\tau,\psi_{\rm rel})
 =q^{2(r-u)(1/2-z)}\lambda_*(c)\vartheta_\tau(c^2)
          \eps_D(1/2,\varphi,\psi_0\circ\Tr_{D/E}).
\]
Here \(j\le u\), so this value is unchanged at \(z+1/2\).
Finally the central and additive transports multiply the chart
quotient by \(\omega_\pi(T)^{2a-i}\omega_\tau(T)^{4a-2i}
q^{(8a-4i)(1/2-z)}\). With \(\omega_B|_{E^\times}=\lambda_*|_{E^\times}\),
\(2i+\delta=2a+1-u\), this gives exactly \S\ref{rev-period-calc-14} arithmetic endpoint
\[
 q^{(4a-2+2u)(1/2-z)}\varphi(T)^a\,
          \eps_D(1/2,\varphi,\psi_0\circ\Tr_{D/E}) .
\]
Indeed the \(\mu\)-values cancel and \(v_D(T)=2\), so the
unramified sign is trivial at \(T\).

For a common ordinary test above the derived Swan, let
\(j=\Sw_E\eta>u\); still \(j<a\) by ordinary
cancellation on \(U_E^a\). We use any integral residue generator in the preceding relative basis,
retain \(\mu\) for its scale, and put \(J=j-u-\delta\ge0\).

Choose the relative vector in the same upper Whittaker
weight as the functional. For even \(u\) the nonzero diagonal
digit translates that weight to the other weights and thus gives
zero; for odd \(u\) there is no middle digit. Its relative value
on \(\diag(b,1)\) is supported on \(U_E^{s_0}\),
where it is \(\chi_E(b)\psi_E(\alpha_{11}(b-1))\). The last
additive factor on \(U_E^{s_0}\) is a character there, trivial on
\(U_E^{u+1}\); choose any extension of Swan at most \(u\) to the
field. Multiplying \(\eta\) by it leaves Swan \(j\). For some
\(d_1\in E^\times\) of valuation \(-J\) the integral of this
product against \(\psi_0(T^{i-a}d_1 b)\) over \(U_E^{s_0}\) is
nonzero. Indeed \(v_E(T^{i-a}d_1)=1-j\), precisely the Tate shell
for \(\psi_0\). Its unit Gauss integral is nonzero. Split it
into cosets of \(U_E^{s_0}\); multiply \(d_1\) by a unit representative
for any nonzero summand. We use the right translate of the quartic
vector by \(n_+(M_{d_1})=n_E(d_1/\mu)\). The original integral
is exactly the preceding nonzero relative unit integral times the
positive common Haar constant. On the test cells \(M_b{\varkappa}_a\) the
first column changes \(d_1\) to \(d'={\varkappa}_a(d_1)\in d_1U_E^a\),
which preserves the additive phase since
\(v_E(T^{i-a}(d'-d_1))\ge a+1-j\ge2\).
The relative upper matrix changing these translates lies in
\(1+P_B^{u+1}\) and has determinant one, so also preserves the
relative vector.

In the dual compute the shell \(v_E b=2J\). As in \S\ref{rev-period-calc-14} the
upper block after absorbing \({\varkappa}_a\) and translating the unrestricted
second column is \(R=M_{d'}(1+H\partial)\) with \(H\in E\).
Its column measure is \(q^J\) times the self-dual two-coordinate
measure for \(H\). At a nonzero value the \(J_BH\)-factor has
lattice translation \(J\). Comparing the two lower blocks after
its left lower diagonal shear \(1+t\partial\), \(t\in F\), with
\(E\)-multipliers is necessary to endomorphism depths
\(a+J-\delta,a+J\). The derivative coefficients give
\[
 v_E t\ge a-J+1-\delta,\qquad
 v_E(bd'H+t[(bd')^\sigma+\partial(bd'H)])\ge a+J+1.
\]
Put \(R_*=a-J+1-\delta=a-j+u+1\). Since \(v_E(bd')=J\),
the term \(t(bd')^\sigma\) has depth at least \(J+R_*\).
Also \(v_E(\partial z)\ge v_E(z)-1\) and
\(v_E t\ge R_*\ge2\). Thus if \(v_E H<R_*\), the term \(bd'H\)
would be the unique shallowest term, of depth less than
\(J+R_*\le a+J+1\). Hence \(v_E H\ge R_*\) in both parities.

We use exactly the Gaussian identity of \S\ref{rev-period-calc-14}:
\[
 P_0(M_b)n_+(R)=n_+((M_bR)^{-1})
     \diag(R^{-1},M_bR)n_-(R^{-1}).
\]
In the right lower block the derivative coefficient of \(R^{-1}\)
has valuation at least \(v_E H+J\ge a+1-\delta\); its physical
weight shift is \(+\delta\), so the error is ordinary and
its trace is zero. The remaining multiplier differs from \((d')^{-1}\)
by valuation at least \(v_E H+J-1\), hence by an ordinary lower
block after the same weight shift. Retain the relative right translate \(n_{-,E}(\mu/(d'))\), which is integral of positive
depth \(j-u\). It normalizes the ordinary group (in physical
coordinates this is an element of \(\GL_2(\OO_E)\))
and the relative scalar subgroup \(1+P_B^{u+1}\) with its
\(\chi_E\circ\det_E\)-action. It need not belong to the Heisenberg type itself.

The two remaining diagonal blocks and their toric upper shears have
precisely \S\ref{rev-period-calc-14} formulas. Namely write \(J=2L+{r_J}\),
\(D_0=T^{-L}bd'=U+Vx\) of field valuation \({r_J}\),
\(H=h+{z_{\rm c}}x\), \(s=Vh+(U+pV){z_{\rm c}}\), \(A=N(D_0)\),
\(A'=A+pVs+s^2\). The diagonal multipliers change from their
values at \(H=0\) by \((1+{z_{\rm c}})^{-1}\) and \(1+s/D_0\). The same
normalizer bounds as in \S\ref{rev-period-calc-14} force their residual scalar diagonal
ratios into \(U_F^l\), \(l=\lceil a/2\rceil\): the right lower
relative translate is integral, so every possible relative factor
still belongs to \(\GL_2(\OO_E)\) after removing the
common translation. Thus the necessary toric tests are
\[
 h\in T^r,\quad {z_{\rm c}}\in T^l,\quad pVs+s^2\in T^{l+{r_J}},
 \qquad r=\lceil(a-J+1-\delta)/2\rceil\le l.
\]
Conversely on these tests the remaining diagonal ordinary errors
have identically zero exponent (against \(M_x E_{11}\)). The
relative diagonal changes already lie in \(U_E^{u+1}\), since
\(v_E(s/D_0)\ge v_E H-1\ge a-j+u\ge u+1\). They may be put to
the right of \(n_{-,E}(\mu/(d'))\) using integral conjugation,
and hence change the whole relative Whittaker value, even if it
is zero, only by \(\chi_E((1+s/D_0)/(1+{z_{\rm c}}))\). No finite torus
condition on the residual value at \(H=0\) is imposed. The extra
upper phase compared with \(H=0\) is trivial:
\(v_F(\partial((bd')^{-1}))\ge-L-{r_J}\) and
\(l+i-a-L-{r_J}=\lceil a/2\rceil-\lfloor j/2\rfloor\ge1\).
Indeed \(i=a-\lfloor u/2\rfloor\) and
\(L+{r_J}=\lceil(j-u-\delta)/2\rceil\).

Thus the entire relative \(H=0\) value multiplies the scalar
column integral already evaluated in \S\ref{rev-period-calc-14}. Its proof works
word for word for this \(r\): if \(V\ne0\), the \({z_{\rm c}}\)-integration
in the branch \(v_F(V)+r\le l\) forces
\(v_Fs\ge v_F(V)+a+1-l\). In the remaining branch, necessarily
\({r_J}=0\), the \(h\)-integration forces \(s\in T^{a+1-r}\).
Both are within the two prior toric bounds and force the held
\(\chi_E(1+s/D_0)\) into its ordinary range. The pure
surviving phase is trivial and the self-dual volume after the sum
is one, including even midpoint. For \(V=0\) the same follows by
integrating the shear \(h{z_{\rm c}}/(1+{z_{\rm c}})\). Here \(r\ge1\) and \(r\le l\)
suffice for those arguments. This leaves the relative
Whittaker value at \(P_{0,E}(\mu^2 b)n_E(d'/\mu)\), times the
central \(\omega_B(\mu)^{-1}\). Replace \(d'\) by \(d_1\) by the
right triviality noted above. The column Jacobian is \(q^J\).

For \(j>u\) the scalar calculation just given uses \(r=j\).
The net exponent at \(\psi_{\rm rel}\) is \(2(j-u)\).
The relative original integral is a nonzero constant
on units. Its ordinary rank-\(2\times1\) functional equation hence
puts its entire dual series in the shell \(v_E(\mu^2 b)=2(j-u)\),
precisely the one just computed. At \(z+1/2\) it contributes
\(q^{-(j-u)}\) times its epsilon at \(z\). Thus the quartic chart
quotient has the identical uniform expression
\[
 q^{2\delta(z-1/2)}\omega_B(\mu)^{-1}\vartheta_\tau(\mu)^{-2}
                     \eps_E(z,\pi_B\vartheta_\tau,\psi_{\rm rel}).
\]
Indeed \(q^{J-(j-u)}=q^{-\delta}\); its other determinant and
Haar constants are precisely those obtained above. The computed
quartic shell is nonzero, so its own functional equation removes
all other determinant shells. The same central and additive
transports now give \(\varphi(T)^a\) and exponent
\[
 (8a-4i)-2\delta+2(j-u)=4a-2+2j ,
\]
as required for this shell.

It remains to prove the scalar factor identities used above.
Let \(\kappa\) be any quasi-character of \(E^\times\), so this
calculation applies to both the common and noncommon tests. Write
\[
 \pi'=R=\pi_B\otimes\chi_E^{-1},\qquad
 \eta=\chi_E\kappa,\quad j=\Sw_E\eta,\qquad
 \xi=\rho(\eta\circ N)=\lambda_*(\kappa\circ N)
 \quad\text{on } D=D_* .
\]
Put \(r=\max(u,j)\), \(s=\lfloor r/2\rfloor+1\),
\(h=\lceil r/2\rceil\). Here \(u\ge1\).
Choose the ordinary centre \(A_\eta\) of \(\eta\) on \(U_E^s\), zero
if this restriction is trivial, and take \(C=\alpha+A_\eta\). It has
valuation \(-r\). If \(j\le u\), its normalized residue is nonrational,
including at equality; if \(j>u\), the residue is a nonzero scalar.
The same \(C\) is an ordinary centre of \(\pi'\eta\) on
\(1+\pp_E^s M_2(\OO_E)\), and of \(\xi\) on \(U_D^s\),
relative to \(\psi_E\) and its trace pullback. Indeed the quadratic
term in either determinant or norm has depth \(2s>r\).

In the matrix and one-dimensional Godement--Jacquet equations use
the inverse ordinary character supported on these two groups, and the
normalized type trace in the matrix equation, extended by zero from
its compact-mod-centre inducing subgroup. Both original integrals
are positive volumes. The Fourier supports are
\(C(1+\pp_E^h M_2(\OO_E))\) and \(C U_D^h\); the
additive kernel there is the common \(\psi_E(\tr y)\).
This uses conductor ideal \(\pp_E\) and the unramified,
trace-self-dual integral algebra of \(D/E\).
Write \(\sigma\) for its Frobenius involution. Uniquely express each
matrix in \(C(1+\pp_E^h M_2(\OO_E))\) as \(y=g(1+v)\), where \(g\in C U_D^h\)
is a multiplication, and \(v=M_b\sigma\) with \(b\in\pp_D^h\).
The integral algebra is \(M_2(\OO_E)=\OO_D+\OO_D\sigma\)
by the independent residue operators and Nakayama. The Jacobian,
determinant absolute value, and multiplicative/additive Haar conversion
are constant on the whole chart. Semilinear maps have trace zero,
so \(\tr y=\Tr_{D/E}g\).

Suppose first that \(j\le u\). For odd \(u\) the element \(1+v\)
is already ordinary and its matrix trace exponent is
\(\tr(Cv)=0\); the field is scalar on the
one-dimensional inducing type and has the aligned field label.
For even \(u=2h\), the normalized residue \(c\) of \(C\), also of
\(g\), is nonrational. The map \(\Ad_{g^{-1}}-1\)
on semilinear operators is multiplication by \((g^\sigma+g)/g\),
an integral unit, so take \(Z\) of grade \(h\) with
\((\Ad_{g^{-1}}-1)Z=v\). Conjugation by \(1+Z\) belongs
to the inducing group and sends \(g\) to
\(g(1+v(1+Z)^{-1})\). The resulting difference from \(g(1+v)\)
is a right ordinary factor, with only possible trace digit
\(\tr(CvZ)\). Its leading multiplication digit is
\(N(c)/(c+c^\sigma)\) times the norm of the leading digit of \(b\),
which lies in \(k\) and has zero \(k_2/k\)-trace. The type traces
therefore agree throughout this semilinear fiber. The trace on
\(g^{-1}\) is \(-\xi(g)^{-1}\), by the omitted residue character of Proposition~\ref{rev-period-extraction}, together with the principal and uniformizer
alignments. Overall the matrix phase is \((-1)^{u+1}\) times the
field phase.

Suppose that \(j>u\). Now \(h\ge\lfloor u/2\rfloor+1\), so
\(1+v\) is ordinary for the stripped type \(\pi'\) and its
\(\psi_E(\tr(\alpha v))\) is one. The element
\(g\in E^\times U_D^1\) acts there by the aligned field scalar.
For the determinant twist the remaining fiber factor in the dual
integral is \(\eta(1+N(b))^{-1}\), since
\(\det(1+M_b\sigma)=1+N(b)\). If \(j\) is odd this is one.
If \(j=2h\), the last free digit \(B\in k_2\) gives the sum
\(\sum_B\Psi(aN(B))=1+(q+1)\sum_{t\in k^\times}\Psi(at)=-q\)
for the nonzero ordinary leading coefficient \(a\).
Thus the matrix phase is \((-1)^{j+1}\) times the field phase.

To compare the two absolute factors, take the multiplicative
measures from self-dual additive measures by dividing by
\(\lvert\det y\rvert_E^2\) and \(\lvert g\rvert_D\), respectively.
On the direct supports the corresponding group volumes cancel
the constant Fourier volumes. On the dual chart just used,
\(\lvert\det y\rvert_E=\lvert g\rvert_D=q^{2r}\). The matrix
density divided by the Tate density contributes
\(\lvert g\rvert_D^{-1/2}\), since their exponents in additive
coordinates are \(-1/2-z\) and \(-z\).
The change from the two multiplication coefficients to
\((g,b)\) has Jacobian \(\lvert g\rvert_D\), from \(b\mapsto gb\).
There is no lattice constant, since the integral decomposition
above is unimodular and the two copies of \(\OO_D\) have product
volume \(q^2=\vol(M_2(\OO_E))\). The net multiplier before
the normalized fiber average is therefore
\[
 \lvert g\rvert_D^{1/2}\vol(\pp_D^h)=q^{r+1-2h}.
\]
It is one for odd \(r\). For even \(r\) it is \(q\), while
the average gives \(-1/q\) in either case, from the trace
divided by the type dimension \(q\) when \(j\le u\), and
from the norm sum divided by \(q^2\) when \(j>u\). Thus
\[
 \eps_E(z,\pi_B\kappa,\psi_E)=(-1)^{r+1}
               \eps_D(z,\xi,\psi_E\circ\Tr_{D/E}).
\]
The unramified quadratic induction constant for this differential is
\(-1\), and the unramified sign applied to the Tate factor has exponent
\(r\). The right side is exactly the standard factor of
\(\Ind_{D/E}(\lambda_*\unr_D(-1))
\otimes\kappa\). Both determinants on \(E^\times\) are the
aligned central character times \(\kappa^2\), so change of
differential transfers this equality both to \(\psi_{\rm rel}\) and to \(\psi_B\).
Taking \(\kappa=\vartheta_\tau\) gives the common tests.
Taking \(\kappa=\chi_E^{-1}\theta\eta_0\) for each character
\(\eta_0\) trivial on \(U_E^{j_{{\rm d},0}}\) gives the entire
family used for the two-coset inversion. In the latter case
\(j=N\ge a>u\), including arbitrary unramified twists.
Proposition~\ref{rev-period-extraction} supplies exactly the omitted residue character at even derived level, the residue character at odd level, the principal action, and the uniformizer value used here.
\end{proof}

\subsubsection{Ramified tests at and beyond the first nonrational digit}
\label{rev-period-calc-22}

\begin{proposition}[Matching tests beyond half the nonrational defect]\label{rev-period-prop-22}
Suppose the first nonrational defining digit of the type in
Proposition~\ref{rev-period-prop-13} has defect \(e=d-2<a\).
For a ramified test of the same break and leading residue write
\(v_*\) for the valuation of the test polynomial at the rational
companion divided by \(T\). The quartic and interior factors agree
for \(e/2<v_*<e\) and for the saturated range \(v_*\ge e\).
\end{proposition}
\begin{proof}
Use the early branch of \S\ref{rev-period-calc-13},
with \(1\le e=d-2<a,\ n=2a-1-e,\ \ell=a-e\).
We first check the choice of rational companion. All comparisons
of matrices here use the common power coordinates on \(K^2\).
For the period-two matrix degree write \(\nu\), and let
\(x\) be the chosen rational companion. Then
\[
 \nu(X-x)=e+1,\qquad \nu(Z-x)=v_*+1.
\]
Indeed the difference has only a last column. The two terms of
the divided polynomial have opposite valuation parities, and
the second basis vector has weight one. The formulas include
an identical polynomial, with infinite degree for zero.
For any other maximal rational approximation \(\widetilde x\)
one has \(\nu(\widetilde x-x)\ge e+1\). Consequently every
value \(v_*<e\) is unchanged and the condition \(v_*\ge e\)
is unchanged. Corrections of degree at least \(a+1\) to the
ordinary companions \(X,Z\) also preserve these alternatives,
since \(e<a\). In fact trace duality on the increment
lattice \(P^a\) gives the annihilator \(P^{1-a}\), hence
precisely \(P^{a+1}\)
for a change of the integral frequency. If the corrected
matrix is not yet a companion, use the first cyclic vector
and its new uniformizer multiple. The basis change is in
\(1+P^a\), since the second vector of weight one changes
by degree at least \(a+1\). Its conjugation of a degree-one
matrix costs at least \(a+1\) as well.

Fix the adjusted companion of Proposition~\ref{rev-period-prop-13}
and put \(D=K[X]\), \(E_x=F[x]\). Write \(\Lambda_0\) for the
interior inducing character on \(\mathcal C=D^\times(1+P_K^a)\) and
\(\lambda_0=\Lambda_0|_{D^\times}\). The adjustment at the fixed
approximant matches the character on \(U_{KE_x}^{\lfloor n/2\rfloor+1}\).
It preserves \(\mathcal C\) and its character,
since corresponding multipliers differ relatively by \(P_K^a\)
and the ordinary law is unchanged. We evaluate the character
at the actual new multipliers. Use the extension on \(J\)
chosen there by twisting on \(J/J^1\). This choice leaves the upper
functional available. Indeed \(f\kappa\in N_4\cap J\), with
\(f\in D^\times,\ \kappa\in1+P^{\lceil n/2\rceil}\), fixes \(1\).
Thus \(f^{-1}-1\in\pp_D^{\lceil n/2\rceil}\) and \(f\kappa\in J^1\).

Put \(\mathcal D=F^\times\langle X\rangle(\mathcal C\cap J^1)\).
On \(\mathcal D\) the type acts by the scalar \(\Lambda_0\).
For \(t\in\mathcal C\), Proposition~\ref{rev-period-extraction} gives
\[
 \tr\Lambda(t)=\Lambda_0(t)
 \begin{cases}
  1,& n\text{ odd},\\
  q,& n\text{ even and }t\in\mathcal D,\\
  -1,& n\text{ even and }t\notin\mathcal D.
 \end{cases}
\]
Indeed at even \(n\) the weights are the translates of
\(\Lambda_0\) by the nontrivial characters of
\(\mathcal C/\mathcal D\simeq k_2^\times/k^\times\), each once.
This uses the missing weight in the trace, without requiring a
vector of that weight.

For a multiplier \(u_0+u_1x\) of degree at least \(i\)
one has \(2v_K(u_1)\ge i-1\). The lift with \(\widetilde x\)
in place of \(x\) therefore differs by degree at least \(i+e\),
also for negative \(i\). This applies to both coefficients of
an \(E_x\)-linear endomorphism \(M_u+M_v\sigma\) of \(KE_x\),
where \(E_x=F[x]\) and \(\sigma\) acts on the constants.
Indeed its degree is the smaller of the coefficient degrees,
since the two residue operators \(1,\sigma\) are linearly
independent over \(k_2\). Thus the two centralizer lattices
of degree \(i\) have the same image modulo \(P^a\) for
\(i\ge\ell\). In particular the enlarged unit group and
its middle subgroups are independent of the choice of maximal approximation.

The shifted chain has the same independence. Put
\(N=g_x(X)/T\) and
\(m_0=(n_{\widetilde x}+n_x)/T,\ l_0=(p_{\widetilde x}+p_x)/T\).
In \((1,X,N,XN)\) the change from \(N\) to
\(\widetilde N=N+m_0+l_0X\) and the corresponding fourth column is
\[
 \begin{pmatrix} I & M_{m_0+l_0x}\\0& n(Tl_0)\end{pmatrix},
 \qquad n(c)=I+cE_{12}.
\]
This follows from \(X^2=p_x X+n_x+TN\). The upper block
has degree at least \(e\), and \(Tl_0\) has degree at least
\(e+1\). The matrix and its inverse preserve all the weights
\((0,1,w,w+1)\) for \(0\le w\le e\). Conjugation by this
upper unipotent preserves the generic character. The ordinary
trace is transported with \(X\), so its probability projector
is carried to the same projector in the new coordinates.
This identity concerns a change of rational approximation
at fixed \(X\). For a change of \(X\) itself we take the
upper functional of \S\ref{rev-period-calc-13} in its new
cyclic flag and form the shifted projector there. Equality
of the ordinary characters on \(1+P^a\) alone would not
identify their extensions to a shifted chain.
For the actual test change \(x\mapsto Z\), these bounds instead
use \(v_*\). Thus in the earlier range one can regroup at
\(w=v_*\), while the inducing group continues to use a maximal
rational approximation at \(w=e\).

We record the support calculation for both ranges. Put
\(w=\min(v_*,e)\), \(Y=g_Z(X)/T\), \(Y'=g_X(Z)/T\) and
\(C=M_{N_{KE_Z/E_Z}(Y')}\). These field arguments have orders
\(w,w,2w\), respectively, by the distinct residue lines at a tie.
Use the opposite test vector supported on \(N_2E_Z^\times H_2\),
where \(H_2=1+P_2^a\). Its values on \(E_Z^\times H_2\) are the
inducing character, with field part \(\vartheta_\tau\). This gives
a Whittaker vector by compact induction, since fixing \(e_1\) forces
the field multiplier into \(U_{E_Z}^a\) on the intersection with
\(N_2\), and the ordinary law there is \(\psi_a(-u_{12})\).

In \((1,X,Y,XY)\) take weights \((0,1,w,w+1)\).
For any vector with the ordinary right law on this chain, the
two off-diagonal blocks of \(X\), above and below, are
\(TC E_{12}\) and \(TE_{12}\) by \eqref{rev-unr-polynomial}.
Comparing right upper blocks of degree \(a+w\) in the quadratic
order with their left conjugates gives
\(e_2g-e_2\in e_2P_2^{a-w}\). In the dual integral first use
lower blocks \(e_1r\in P_2^{a-w}\), with \(r\) a row.
At \(P_0(g)n_+(c e_2)\) the left conjugate has generic value
\(\psi_a(rc)\), while the right value is one. Thus
\[
 c\in P_2^{a+w}e_2^t=
 (T^{\lceil(a+w+1)/2\rceil}\OO_F,\,
  T^{\lceil(a+w)/2\rceil}\OO_F)^t .
\]
The column then has trivial right value and self-dual volume
\(q^{-w}\). At zero column the full lower blocks give
\(g^{-1}e_1-Ce_1\in P_2^{a+w}e_1\).
On the test support the row condition forces a unit, and the
column condition forces order \(2w\) for the inverse multiplier.
The \(H_2\) errors therefore have degrees at least \(a\) and
\(a+2w\), respectively. Reading the last row and first column
of the multipliers leaves, modulo \(N_2\), the cells
\[
 M_\upsilon H_2,\qquad M_\upsilon H_2 C^{-1},
 \qquad \upsilon\in U_{E_Z}^{a-w}/U_{E_Z}^a .
\]
They are disjoint in each integral by the last row modulo
\(e_2P_2^a\) before right translation. They have equal quotient
measure since the multipliers normalize \(H_2\).
The determinant weight in the dual is \(q^{2wz}\).

We give the common normalization. The column and determinant give
\(q^{w(2z-1)}\). The basis change \eqref{rev-unr-integral-transport}
and the return from \(\psi_a\) to \(\psi_F\) multiply this by
\[
 \omega_\pi(T)^{2a-1}\omega_\tau(T)^{4a-2}q^{(8a-4)(1/2-z)} .
\]
Over \(K\), \eqref{eq:period-equal-rank-local-coefficient} and
the additive change give the same power
\((q^2)^{(4a-w-2)(1/2-z)}\). Their central multiplier is
\(\omega_\pi(T)^{2a}\omega_\tau(T)^{4a}\), since the interior
central character restricts to \(\omega_\pi\) and the restricted
test has value \(\omega_\tau(T)^2\) at \(T\). The inverse field
values remove the excess powers by
\[
 \lambda_0(TY)=\omega_\pi(T)\lambda_0(Y),\qquad
 \lambda_{\tau,K}(TY')=(-1)^w\omega_\tau(T)^2
       \vartheta_\tau(N_{KE_Z/E_Z}Y')
\]
using \eqref{eq:quadratic-unramified-type-label}. The sign comes
from the order \(w+2\) of the test centre.

First assume \(v_*\ge e\). Now \(Z\) itself is a maximal
rational approximation. The lattice comparison above preserves
\(J,J^1,H^1\) since \(\lceil n/2\rceil\ge\ell\).
Keep the very same \(\Lambda\) and upper functional. Only the
ordinary commutator pairing will be computed with the new
approximant. Use \(E_Z\) on the fixed \(K^2\),
\(B=\End_{E_Z}(KE_Z)\), and \(\gamma_Z=T^{-a}Z\).
The normalized corestriction of \S\ref{rev-period-calc-13}
in these coordinates gives
\[
 s_{E_Z}(X-Z)=\frac{n_X+n_Z}{Z}+p_X+p_Z
             =T\,Y'/Z,\qquad Y'=g_X(Z)/T.
\]
In particular \(\alpha_Z=s_{E_Z}(\beta-\gamma_Z)=T^{1-a}Y'/Z\)
has degree \(-n\) with nonscalar first digit. A rational
addition at the same degree cannot cancel the nonrational
digit. This computes the leading pairing even when \(Z\)
is inseparable.

\noindent\proofstep{1}{The induced type}\hypertarget{proofstep:1941661}{}  The \S\ref{rev-period-calc-13} quartic simple type \((J,\Lambda)\) has a natural larger compact-mod-centre group
\[
 G_{\ell}=D^\times(1+P_B^{\ell})(1+P^a),\qquad \mathcal V_{\ell}=\Ind_J^{G_{\ell}}\Lambda .
\]
Every field multiplier is relatively an approximant field multiplier modulo \(P^e\), and hence normalizes the indicated product of unit groups. Moreover its ordinary character on \(H=1+P^a\) is \(G_{\ell}\)-invariant: the only check is \(1+P_B^{\ell}\), where \(\gamma_Z\) commutes, \(\nu(\beta-\gamma_Z)=-n\), and \(-n+{\ell}=1-a\) is exactly the trace-annihilator depth. Thus \(H\) acts on all of \(\mathcal V_{\ell}\) by its scalar. Put \(j=\lceil n/2\rceil\). The index \([G_{\ell}:J]=q^{2(j-{\ell})}\), since at each intermediate degree the field gives its full two-dimensional residue algebra in the four-dimensional matrix grade (with replacement error of depth at least \({\ell}+e=a\)). Multiplying by dimension one or \(q\) of \S\ref{rev-period-calc-13} Heisenberg type gives \(\dim\mathcal V_{\ell}=q^e\). Induction in stages realizes the original representation from this larger type.

\noindent\proofstep{2}{The two unit shells}\hypertarget{proofstep:1942796}{}  Put \(Y=g_Z(X)/T=m+lX\), \(Y'=m+lZ\), \(m=(n_X+n_Z)/T,\ l=(p_X+p_Z)/T\), so both \(Y,Y'\) have valuation
\(e\) and nonscalar normalized residue. We use the grouped chart \(F^2\oplus YF^2\), with chain weights
\((0,1,e,e+1)\). These are the lattice weights: after normalizing by \(X^e\), the two graded
generators have distinct residue lines. Thus the ordinary
law on \(H\) gives the preceding support calculation with \(w=e\),
unit quotient \(U_{E_Z}^{\ell}/U_{E_Z}^a\) and column volume \(q^{-e}\).

\noindent\proofstep{3}{The projected quotient}\hypertarget{proofstep:1943462}{}  The upper companion identity \(P_0(C^{-1})Y=U\) has upper character one as in
\eqref{rev-unr-block-trace}. After its test value is removed it conjugates the zero-column
integrand exactly: \(U^{-1}\diag(I,{\upsilon})U=Y^{-1}\diag({\upsilon},I)Y\)
since \([C,{\upsilon}]=0\). Hence the residual physical quotient is \(L\mathcal V_{\ell}(Y^{-1})P_A
v/LP_Av\) for a Whittaker weight functional \(L\) in this induced model, where \(P_A\) is the normalized test-weight average of \(h_{\upsilon}=\diag(M_{\upsilon},I)\) on the stated
units.

To see this on actual Whittaker vectors, the grouped upper flag
and that of \S\ref{rev-period-calc-13} coincide. The third generator
\(Y\) differs from \(P_*(X)/T\) by a combination of the first two,
and the fourth by the corresponding triangular change. Rescaling
from the type coordinates gives the upper weight
\(\psi_N(u)=\psi_a(u_{12}+T u_{23}+u_{34})\).
Use right translations on the induced model, with
\(v(jg)=\Lambda(j)v(g)\). From the upper functional \(L_0\)
on \(\Lambda\) constructed in \S\ref{rev-period-calc-13} take
\[
 L(v)=\sum_{n\in(N\cap J)\backslash(N\cap G_\ell)}
       \psi_N(n)^{-1}L_0(v(n)).
\]
This has weight \(\psi_N\) and agrees with \(L_0\) on the
summand supported on \(J\). In particular it is nonzero.
Compact induction in stages now gives \(W_v\) supported on
\(NG_\ell\), with
\(W_v(ng)=\psi_N(n)L(\mathcal V_\ell(g)v)\)
for \(g\in G_\ell\). In each original cell a right increment
\(k\in H_2\) has ordinary trace against \(M_Z\), cancelled
by the test. In the dual cell write
\(\upsilon k C^{-1}=\upsilon C^{-1}(CkC^{-1})\).
The conjugated increment lies in \(H_2\) with the same trace
since \(C\) commutes with \(M_Z\). Thus the two cell means
on these vectors really are \(LP_Av\) and
\(L\mathcal V_\ell(Y^{-1})P_Av\) after the stated extractions.

\noindent\proofstep{4}{The ranks of the two projectors}\hypertarget{proofstep:1944621}{}  The elements \(h_{\upsilon}\), modulo \(H\), are the split first diagonal \(E_Z\)-multipliers of depth
\({\ell}\); on the first line the splitting is the identity, and on the other \(Y\) is relatively its
approximant multiplier \(Y'\) modulo \(P^e\), since \(Y-Y'=l(X-Z)\) has depth at least \(2e\). The same
assertion applies to the upper relative \(E_Z\)-root of depth \({\ell}\) and its Whittaker
character. Each family of normalized operators forms a group of order \(q^e\) on \(\mathcal
V_{\ell}\): the respective depth-\(a\) contributions cancel the test and upper characters, since the
upper-left block of \(X\) is \(M_Z\) and the lower cross block is \(TE_{12}\). Let \(P_L\) be the projector onto the upper weight space.
Explicitly the two means use
\[
 \vartheta_\tau(\upsilon)\mathcal V_\ell(h_\upsilon),
 \qquad
 \psi_a(-T[M_z]_{21})\mathcal V_\ell(n_+(M_z)),
 \qquad z\in\pp_{E_Z}^{\ell+e}/\pp_{E_Z}^{a+e}.
\]
These are the grouped matrices themselves. Replacing \(M_z\)
in the second operator and its phase by any matrix congruent
modulo \(P_2^{a+e}\) gives exactly the same operator, since
the extra upper root is in \(H\) with its generic value.
In particular \(LP_L=L\).

Every nonidentity product of an original and an upper group element has, at its first nonzero grade
\(b\in[{\ell},a-1]\), a nonzero upper-triangular matrix with zero bottom-right entry, in the normalized
residue basis \((1,\overline{Y/X^e})\). It is outside the nonsplit field \(k_2\). Write the underlying product as
\(h=h_*+\Delta\), with \(h_*=1+C_*\in1+P_B^b\) the split
lift and \(\nu(\Delta)\ge b+e\) by the preceding relative
comparison. Conjugate by \(y=1+D_*\in1+P_B^{n-b}\),
where \(\ell\le n-b<a\). Both commutators belong to
\(1+P^n\subset H\). With \([y,h]=yhy^{-1}h^{-1}\) one has
\[
 [y,h]-[y,h_*]\equiv D_*\Delta-\Delta D_*
                         \pmod{P^{2a}} .
\]
Indeed the displayed linear commutator has degree at least
\(n+e=2a-1\), and every further term contains at least
one additional positive increment. Its trace against
\(\gamma_Z\) vanishes by cyclicity since \(D_*\) commutes
with \(Z\). Against \(\beta-\gamma_Z\) its degree is
at least \(e>0\). Thus replacing the lifts does not affect
the ordinary value, even at the last visible grade.

For the exact split commutator write \([y,h_*]=1+R\).
Its \(E_Z\)-determinant is one, whence
\(\tr_{E_Z}(R)=-\det_{E_Z}(R)\in\pp_{E_Z}^{2n}\).
As \(n\ge a\), this eliminates the repeated trace against
\(\gamma_Z\) directly. The remaining value is
\[
 \psi_{E_Z}\bigl(\tr_{E_Z}(
       \alpha_Z(D_*C_*-C_*D_*))\bigr).
\]
Here \(\psi_{E_Z}(u)=\psi_F([Z](Zu))\), with \([Z]\)
denoting coefficient extraction in \(1,Z\).
On first digits the radical of this pairing is precisely the
centralizer of the nonscalar residue multiplier, namely
\(k_2\subset M_2(k)\), by the nondegenerate matrix trace.
We can therefore choose \(D_*\) to give a nontrivial scalar.
Invariance of trace under conjugation annihilates every
nonidentity product in the two averages.

Taking traces in the two normalized averages gives
\[
  \operatorname{rank}P_A=\operatorname{rank}P_L=1,\qquad \tr(P_A P_L)=q^{-e}.
\]
 The functional restricts nontrivially to \(\mathcal
V_{\ell}\) by the initial seed. It belongs to the one-dimensional upper-weight line. Taking a nonzero
vector on the original line makes the original integral nonzero and gives residual ratio
\(q^e\tr(\mathcal V_{\ell}(Y^{-1})P_A P_L)\).

\noindent\proofstep{5}{The finite trace in field coordinates}\hypertarget{proofstep:1947028}{}  Write \(W\in\pp_{KE_Z}^{\ell}/\pp_{KE_Z}^a\) as multiplication in the quadratic \(Z\)-plane. Set \(q_0=1+\Tr_{K/F}W\), \(U_0=q_0^{-1}\Tr_{K/F}(WY)\). Then \(h_{q_0} n_+(U_0)\) is exactly \(1+W+W^\sigma\sigma\) on the physical \(K^2\), by applying it to the two rational summands \(F^2,YF^2\). In this formula \(U_0\) need not be a multiplier.
It is congruent to \(q_0^{-1}\Tr(WY')\) modulo \(P_2^{a+e}\)
because \(Y-Y'\) has degree at least \(2e\) and
\(\ell+2e=a+e\). The preceding cancellation therefore applies
with the actual \(U_0\). The graded map
\(W\mapsto (\Tr W,\Tr(WY)/X^e)\) is an isomorphism on every grade, since \(\overline{Y/X^e}\notin k\); the multiplier \(q_0^{-1}\) does not change that assertion. Thus these \(q^{2e}\) lifts give precisely the ordered products in the two projectors, retaining their upper phase \(\psi_a(T[U_0]_{21})\).

\noindent\proofstep{6}{Conjugation to a \(K\)-linear operator}\hypertarget{proofstep:1947754}{}  Define \(C_W\in P_K^{\ell}\) by the convergent lifting equation
\[
 (1+W)C_W+W^\sigma=Y C_W(Y^\sigma)^{-1}(1+W^\sigma+W C_W).
\]
There is a unique such solution. The linear coefficient on every grade is \(C\mapsto C+YC(Y^\sigma)^{-1}\).
After identifying the two successive lattice lines by powers
of \(X\), the second summand on the graded pair is
\(\lambda\mathsf P^e\), where \(\mathsf P\) interchanges the
lines and \(\lambda=\bar u/\bar u^\sigma\),
\(\bar u=\overline{Y/X^e}\notin k\). The determinant of
\(I+\lambda\mathsf P^e\) is \((1+\lambda)^2\ne0\) in either
parity, and on the multiplier line the factor is
\(1+\lambda\). Higher terms in the equation gain at least \({\ell}\). More explicitly, on the whole range of degrees below \(a\) one may use the exact \(E_Z\)-multiplier \(Y'\) instead of \(Y\) because the relative cost is \(e\) and \(e+{\ell}=a\). The corresponding equation has its unique solution in the multiplier algebra. This proves \(1+C_W\sigma\in G_{\ell}\). Conjugation by it makes \(Y^{-1}(1+W+W^\sigma\sigma)\) the exact \(K\)-linear element
\[
       g_W=Y^{-1}(1+W+W^\sigma C_W^\sigma) .
\]
The parenthesis is a field principal unit times \(H_K^a\): it is a fixed-approximant multiplier modulo grade \(a\), and lifting that multiplier into the type field costs at least \({\ell}+e=a\). The parenthesis therefore acts by the scalar \(\Lambda_0\).
The full element \(g_W\) lies in \(\mathcal C\setminus\mathcal D\)
because of the residue of \(Y/X^e\). 

\noindent\proofstep{7}{The induced character}\hypertarget{proofstep:1949080}{}  The element \(g_W\) fixes exactly the identity coset in \(J\backslash G_{\ell}\) whenever it is conjugated into \(J\): a nontrivial coset has a least off-field graded component in \([{\ell},j-1]\) after field-digit division, and conjugation by the nonscalar residue of \(Y/X^e\) moves that component. The degree-\({\ell}\) perturbation of the endpoint has no effect at its first grade. This last argument can equivalently be made on each successive quotient \((1+P_B^b)/(1+P_B^{b+1})\) after normalizing by the distinguished uniformizer; the distinguished uniformizer agrees there with scalar uniformizer multiplication. The induced character formula now gives
\[
       \tr\mathcal V_{\ell}(g_W)=(-1)^e\Lambda_0(g_W).
\]
For even \(e\), \(n\) is odd and the matched extension is a character. For odd \(e\), \(n\) is even and \S\ref{rev-period-calc-13} finite omitted-character normalization on the nonrational residue gives the minus sign.

It follows that the quartic angular quotient, including its source endpoint, is exactly
\[
 (-1)^e q^{-e}\sum_W \vartheta_\tau(q_0)\psi_a(T[U_0]_{21})\Lambda_0(g_W).
\]
For the interior factor use Lemma~\ref{rev-period-arithmetic}
and apply Lemma~\ref{lem:period-equal-rank-angular-cells} over \(K\)
to \(X,Z\). The two odd Swans are \(2a-1\), the leading norms
agree and the centres \(TY,TY'\) have order \(e+2\). The test
character is \eqref{eq:quadratic-unramified-type-label}. After
extracting the centres the normalized sum is
\[
 q^{-e}\sum_{\upsilon\in U_{KE_Z}^{\ell}/U_{KE_Z}^a}
 \Lambda_0(VM_\upsilon V^{-1})\lambda_{\tau,K}(\upsilon)
 \psi_{a,K}\bigl(T\partial_Z(Y'(1+\upsilon^{-1}))\bigr),
 \qquad V=n(p_X+p_Z).
\]
Indeed for \(\upsilon=A+BZ\) the difference of \(VM_\upsilon V^{-1}\)
from \(M_{A+BX}\) has degree at least \(\ell+e=a\). Thus the
ordinary trace in \eqref{eq:period-angular-dual-summand} combines
with the field value to give exactly the displayed \(\Lambda_0\).
The second row of \(mI+lM_X+Tl^2n(p_Z)\) is that of \(M_{Y'}\),
giving the displayed upper exponent. This calculation permits
an arbitrary source field character with the required ordinary
restriction. The change of variables below includes \(e=1\),
since \(e,\ell\) are both positive even at \(a=2\).

To compare these scalar sums and complete the critical branch,
keep the preceding notation and view \(L=KE_Z\) as the algebra of quadratic multiplication matrices in the fixed \(K^2\). Put \(y=Y'=m+lZ,\ c=Tl=p_X+p_Z\); in these matrices
\[
        X=Z+T M_y\partial_Z,\qquad Y=M_yV,\qquad V=1+cE_{12}.
\]
In particular \(v_P(V-I)=2v_K(c)-1\ge e\) (with infinity allowed). Write \(w\) for the field element with multiplication \(W\). We first use the preceding Sylvester equation with \(Y\) replaced by the exact scalar matrix \(M_y\). Its unique contracting solution \(C^{(0)}\) is itself a multiplication by an element of \(L\), of valuation \(\ge {\ell}\), since the same equation can be solved in \(L\) with the invertible leading coefficient \(1+y/y^\sigma\).

Define
\[
                 {\upsilon}=1+w+w^\sigma(C^{(0)})^\sigma\in L.
\]
This gives an isometric bijection \(\pp_L^{\ell}\to U_L^{\ell}\), preserving the quotients modulo \(\pp_L^a\): the difference of the two small solutions at \(w,w'\) has valuation at least \(v_L(w-w')\) by the equation and its integral linear inverse, so the correction to \(1+w\) gains \({\ell}\) in differences. The equation diagonalizes the \(E_Z\)-linear operator \(y^{-1}(1+w+w^\sigma\sigma)\) to multiplication by \({\upsilon}/y\). Its two-dimensional determinant and trace give the exact identities
\[
 N_{L/E_Z}{\upsilon}=1+w+w^\sigma=q_0,\qquad
 \Tr_{L/E_Z}({\upsilon}/y)=\Tr_{L/E_Z}((1+w)/y).
\]
Indeed the determinant of \(u+v\sigma\) is \(Nu+Nv\) and its trace is \(\Tr u\) in characteristic two. Consequently
\[
  \Tr_{L/E_Z}(y(1+{\upsilon}^{-1}))
     =\frac{\Tr_{L/E_Z}(wy)}{q_0}.
\]
To check it multiply the second trace identity by \(Ny\), obtaining \(\Tr(y\upsilon^\sigma)=\Tr(y^\sigma(1+w))\), and use \({\upsilon}^{-1}={\upsilon}^\sigma/q_0\). Since \(V e_1=e_1\), the matrix \(q_0^{-1}\Tr(WY)\) has first column exactly that of \(M_{\Tr(wy)/q_0}\). Both the upper phase and \(\vartheta_\tau(q_0)=\lambda_{\tau,K}({\upsilon})\) are therefore exactly the arithmetic factors at \({\upsilon}\), in every parity and before truncation.

It remains to check the \(K\)-linear factor \(F=1+W+W^\sigma C_W^\sigma\) against \(VM_{\upsilon}V\) in the ordinary character.  First, \(\Lambda_0(F)=\Lambda_0(M_{\upsilon})\). In the matrix equation introduce a formal variable \(t\) and replace \(Y,Y^\sigma\) by \(M_y(1+tJ),M_{y^\sigma}(1+tJ^\sigma)\), \(J=V-I\). Write \(C(t)=\sum_{r\ge0}t^r C_r\) for its small solution, \(C_0=M_{C^{(0)}}\). Then \(v_P C_r\ge {\ell}+re\). Indeed the derivative in the unknown at the constant solution is \(D\mapsto D+M_y D M_{y^\sigma}^{-1}\) plus terms raising filtration by \({\ell}\); it is invertible integrally on every grade by the graded Sylvester check above. Successive coefficients in \(t\) are obtained by this inverse. Each explicit factor \(tJ\) or \(tJ^\sigma\) gains \(e\), and every term involving a lower unknown coefficient also has degree at least \({\ell}\) in total beyond this count. Conjugating by \(M_y,M_{y^\sigma}^{-1}\) preserves depth. This proves the bound by induction and permits evaluation at \(t=1\). In particular
\[
 F=M_{\upsilon}+\dot F\pmod{P_K^{2{\ell}+2e}},\qquad
 \dot F=W^\sigma C_1^\sigma\in P_K^{2{\ell}+e}.
\]
Here \(2{\ell}+2e=2a\) and \(2{\ell}+e\ge a\). Thus the relative change is ordinary, and in its trace against \(T^{-a}X\) we may replace \(X\) by \(Z\), since \((e+1)+(2{\ell}+e)=2a+1\). The output of depth \(2a\) in the displayed congruence is also invisible after multiplication by the uniformizer \(Z\).

Apply \S\ref{rev-period-calc-13} normalized \(L\)-bimodule corestriction \(s=s_{E_Z}\), extended over \(K\), to the coefficient of \(t\) in the equation. All factors other than its single occurrence of \(J\), \(J^\sigma\), or \(C_1\) are multiplication matrices in \(L\). Therefore \(s(C_1)\) satisfies exactly the scalar differentiated equation for the deformation
\[
        y(t)=y(1+t s(J)),\qquad y^\sigma(t)=y^\sigma(1+t s(J)^\sigma).
\]
Indeed put \(\rho=y/y^\sigma,\ c_0=C^{(0)}\) and
\(d_J=s(J)=c/Z\) by the last-column formula.
Bimodule linearity and commutation with \(\sigma\) give
\[
 (1+w+\rho(1+w^\sigma))s(C_1)
   =\rho c_0(1+w^\sigma+w c_0)(d_J+d_J^\sigma).
\]
The two terms \(\rho w c_0 s(C_1)\) cancel in characteristic two.
The coefficient on the left reduces to \(1+\lambda\ne0\).
Each term before corestriction contains exactly one variation,
so this argument also works for inseparable \(E_Z/F\), when
\(s\) vanishes on multiplication matrices.
Thus \(s(\dot F)=w^\sigma s(C_1)^\sigma\) is precisely
the derivative \(\dot {\upsilon}\) of the selected numerator. Its determinant identity \(N {\upsilon}(t)=q_0\) holds over the dual numbers, since the two \(y(t)\)-factors cancel in that identity. Hence \(\Tr_{L/E_Z}(\dot {\upsilon}/{\upsilon})=0\). By \S\ref{rev-period-calc-13} defining trace identity, with \(\partial_Z=[Z]\),
\[
 \Tr_{K/F}\tr_K(Z\dot F M_{\upsilon}^{-1})
   =\partial_Z\bigl(Z^2\Tr_{L/E_Z}(\dot {\upsilon}/{\upsilon})\bigr)=0.
\]
This proves the claimed equality of the ordinary characters. It treats every order in \(w\); just the second and subsequent variations in the known grade-\(e\) operator \(V-I\) are invisible.

Finally, write \({\upsilon}=A+BZ\), \(q_X=A+BX\). The identity \(VM_{\upsilon}V+M_{\upsilon}=cB(I+p_XE_{12})\) gives \(\Lambda_0(VM_{\upsilon}V)=\Lambda_0(M_{\upsilon})\). Indeed \(M_{q_X}^{-1}X\) is a scalar plus a scalar multiple of \(X\); both have zero trace against \(I+p_XE_{12}\). Replacing \(M_{q_X}^{-1}\) by \(M_{\upsilon}^{-1}\) in the trace defining \(\Lambda_0\) costs depth at least \(a={\ell}+e\); the difference \(VM_{\upsilon}V-M_{\upsilon}\) already has that same depth, so the discarded trace after multiplication by \(X\) is invisible. This proves pointwise equality of the physical and arithmetic summands under the isometric variable change, with the physical factor \((-1)^e\lambda_0(Y)^{-1}\) outside. The unramified restriction sign at the arithmetic test centre \(TY'\) is \((-1)^{e+2}=(-1)^e\) and its norm is \(T^2N(Y')\). Thus the automorphic and arithmetic functional equations agree on every \(v_*\ge e\) early critical shell with the \S\ref{rev-period-calc-13} alignment. The common normalization above with \(w=e\) gives \(q^{(8a-4-2e)(1/2-z)}\omega_\pi(T)^{2a-1}\omega_\tau(T)^{4a-2}\lambda_0(Y)^{-1}\vartheta_\tau(NY')^{-1}(-1)^eG_{-,K}\), where \(G_{-,K}\) is the normalized arithmetic angular sum. All statements include even \(e\), vanishing \(l\), and inseparable approximant or test fields.

For the near-elliptic trace in the induced positive-derived type,
use the finite module \(V_G\) of the saturated calculation, with \(e=d-2<a,\ r=2a-1-e,\ {\ell_0}=a-e,\ j=\lceil r/2\rceil,\ s_0=\lfloor r/2\rfloor+1\). Take an earlier rational test displacement \(e/2<v<e\) and let \(\delta=e-v\). Suppose \(t=t_D h\), \(t_D\in D^\times\), \(h\in1+P_K^a\), and its fixed approximant-torus coefficient lift \(t_B\in D_*^\times\) satisfies \(v_{D_*}(t_B^\sigma/t_B-1)=\delta\), with a scalar normalized unit residue for \(t_D\). In particular this applies to the divided-polynomial endpoint times a principal multiplier of depth \(>\delta\) whenever that endpoint has this relative Frobenius depth. Then
\begin{equation}\label{rev-period-local-22-1}
\tr_{V_G}(t)=(-1)^v q^\delta\Lambda_0(t).
\end{equation}
The scalar on \(h\) is already the quadratic ordinary character. Since \(G\) normalizes it, factor it off and use \(t=t_D\) below.

Write \(G=G_{\ell_0}\) in the fixed approximant model and
\(D_*=KE\). The representatives of \(G/J\) are
\[
    g=1+C\sigma,\qquad C\in\pp_{D_*}^{\ell_0}/\pp_{D_*}^j.
\]
Indeed \(1+P_B^{\ell_0}\) surjects onto the cosets since the
field normalizes the enlarged unit group and \(H\subset J\).
Each of its elements has a unique expression
\(u+v\sigma\) with \(u\in U_{D_*}^{\ell_0}\),
\(v\in\pp_{D_*}^{\ell_0}\), by reduction on the unramified
residue plane and successive lifting. The multiplier \(u\)
belongs to \(J\), since replacing \(x\) by \(X\) in its
increment costs at least \(\ell_0+e=a\). Right division
therefore gives \(C=v/u^\sigma\), with all changes in
\(\pp_{D_*}^j\) absorbed by \(1+P_B^j\). The number
\(q^{2(j-\ell_0)}\) equals the index computed in step~(1).

Set \(i=v(C)\), with the zero coset treated by continuity, and \(t=t_B(1+D_0)\), where \(D_0\) is \(K\)-linear of degree at least \(e\) by the relative field comparison in \S\ref{rev-period-calc-13}. The ordinary error between the two group commutators \({c_t}=g^{-1}tgt^{-1}\) and \(c_{t_B}=g^{-1}t_B g t_B^{-1}\) acts trivially. Indeed \(h_0=c_{t_B}^{-1}{c_t}\in1+P^a\), and since \(t\) commutes with \(\beta\), direct cyclic transport gives
\[
 \tr_F\big(\beta(h_0-I)\big)=
 \tr_F\big(\beta(1+D_0)^{-1}(g^{-1}D_0g-D_0)\big).
\]
The \(K\)-linear part of \(g^{-1}D_0g-D_0\) has degree at least \(e+2i\); its \(K\)-semilinear part has zero \(F\)-trace against every \(K\)-linear matrix. In the linear contribution from \(\gamma\), the trace of \(\gamma(g^{-1}D_0g-D_0)\) vanishes exactly since \(g\in B^\times\). Each remaining \(\gamma\) term has at least one extra factor \(D_0\) and hence relevant degree \(2e+2i\ge2a\) before multiplication. Against \(\beta-\gamma\), of degree \(-r\), already \(e+2i\ge r+1\). This proves the ordinary cancellation even in the first admissible grade.

Set \(r_t=t_B/t_B^\sigma\) and \(n_C=N_{D_*/E}C\). Direct multiplication gives
\[
 c_{t_B}=\frac{1+r_t^\sigma n_C+(1+r_t)C\sigma}{1+n_C},\qquad
                      \det_Ec_{t_B}=1.
\]
Its off-torus digit begins in degree \(i+\delta\). If that degree is below \(j\), it does not fix the coset. At equality \(i+\delta=j<s_0\), the Heisenberg trace vanishes by the nonzero off-torus middle digit, because the normalized action of \(t\) on the original type is scalar. Thus the contributing range is exactly
\(i\ge i_0=s_0-\delta\), with
\(i_0-\ell_0=v-\lfloor e/2\rfloor>0\).
The scalar assertion used here follows from
Lemma~\ref{rev-period-scalar-x} and
Proposition~\ref{rev-period-extraction}, since
\(t_D\in X^{\mathbb Z}k^\times U_D^1\). The simple character here is \(\chi_E\circ\det_E\) times the derived trace against \(\alpha=s_E(\beta-\gamma)\), with ordinary base \(\psi_E\). Its value is
\[
        \psi_E\left(b_t n_C/(1+n_C)\right),\qquad
            b_t=\Tr_{D_*/E}(\alpha(r_t^\sigma-1)).
\]
Only the linear part in the displayed commutator has nonzero \(E\)-trace. The leading digit of \(r_t^\sigma-1\) after division by a rational uniformizer power is rational and nonzero: its Frobenius conjugate has the same leading digit since \(r_t r_t^\sigma=1\) in characteristic two. Since the leading digit of \(\alpha\) is nonscalar, \(v_E(b_t)=\delta-r\).

Put \(L=j-i_0\). On the shell \(i<j\) write \(C=x^i c\).
The norm on \(c\) modulo \(U_{D_*}^{j-i}\) is uniform on
\(\OO_E^\times/U_E^{j-i}\). Indeed the residue norm is
surjective and on each positive grade the induced map is
the surjective residue trace. Hence \(n_C\) is uniform on
the shell of order \(2i\) modulo \(\pp_E^{i+j}\). As
\(i+j\ge r+1-\delta\), this suffices for the additive
character. The map \(z\mapsto z/(1+z)\) is an isometric
involution of that shell, so one may replace
\(n_C/(1+n_C)\) by \(n_C\) in the sum, also at zero.

With \(C=x^{i_0}c\) put \(\lambda=b_t x^{2i_0}\).
Then \(v_E\lambda=1-L\), since \(j+s_0=r+1\).
The sum over \(c\bmod\pp_{D_*}^L\) of
\(\psi_E(\lambda Nc)\) is \((-1)^Lq^L\).
It is one for \(L=0\), and for \(L=1\) it is
\(1+(q+1)(-1)=-q\) by the residue norm.
For \(L\ge2\) vary \(c\) by \(x^{L-1}z\) in the last digit.
The norm changes modulo \(\pp_E^L\) by
\(x^{L-1}\Tr_{D_*/E}(c^\sigma z)\). Thus only \(x\mid c\)
survives, the last digit giving \(q^2\), and division by
\(x\) leaves the sum of length \(L-2\) at \(\lambda x^2\).

Finally \(L=\delta\) for odd \(r\) and \(L=\delta-1\) for
even \(r\). The dimension of the original type is respectively
one and \(q\), and \(L\equiv v\bmod 2\) in both cases since
\(r=2a-1-e\). This proves \eqref{rev-period-local-22-1},
including the case \(L=0\).
This trace alone does not evaluate additional angular cells before a shallow rational trace coordinate is removed.

To determine the angular shell for the remaining interior defect, let \(e/2<v<e<a\), \(b=a-e\), \(s=e-v\), \({\ell}=a-v=b+s\). We use \(N=(X^2+p_*X+n_*)/T\), \(N_0=N+N^\sigma\), \(Y=(X^2+p_ZX+n_Z)/T\), and \(E_Z=F[Z]\). In the unshifted \((F^2,NF^2)\)-splitting the upper group in the enlarged model of dimension \(q^e\) has representatives \(n_+(tN_0)\), \(t\in\pp_{E_x}^b/\pp_{E_x}^a\). Indeed each is exactly \(1+t(1+\sigma)\) in \(K^2\), and the upper character is \(\psi_a(T[tN_0]_{21})\). For precision set \(\eta_x=(g+h x)/T\), where
\(g=n_X-n_*,\ h=p_X-p_*\). In the rational power plane
\[
 N=M_{\eta_x}+hM_{\eta_x}\partial_x,\qquad
 N_0\equiv M_{\Tr_{KE_x/E_x}(\eta_x)}\pmod{P_2^{2e}}.
\]
The first identity follows from \(X=x+T M_{\eta_x}\partial_x\).
The second uses \(\nu(h)\ge e+1,\ \nu(\partial_x)=-1\).
The trace multiplier has degree exactly \(e\) because the
first residue is nonrational in characteristic two.
Thus \(tN_0\) runs over the upper multiplier lattice of
degree \(b+e\) modulo \(P_2^{a+e}\), since \(b+2e=a+e\).
Its normalized operator is unchanged by any matrix lift
modulo that last ideal, exactly as in step~(4).
The upper mean \(P_L\) has rank one by the same conjugation
test as above, using \(x,N\) for the two lines and \(b=a-e\).
In fact the normalized residue of \(N\) gives the same nonsplit
test against the upper triangular digits. Write \(P_L=v_L L\)
with \(L\) the upper functional just constructed and
\(L(v_L)=1\). Take the actual induced vector supported on \(G_b\)
with value \(v_L\) there at the identity. Its Whittaker function
on \(G_b\) is \(W(g)=L(\mathcal V_b(g)v_L)
=\tr(P_L\mathcal V_b(g))\).

Project this vector to the shifted ordinary character of
\S\ref{rev-period-calc-18}. For \emph{every} inducing vector
the value at one is preserved, because upper/lower elimination
uses only the left weight and the scalar on \(1+P^a\).
The two diagonal lifts of depth \(\ell\) belong to \(G_b\):
their differences from the \(E_x\)-split lifts have degree
at least \(\ell+v=a\). For the shifted character, work in the \(N\)-basis.
The diagonal lifts are split \(x\)-multipliers of depth
\(\ell\) modulo block errors of degree \(a\). The diagonal
blocks of \(X\) are \(M_x\) and \(M_{x_2}\equiv M_x\bmod
P_2^{e+1}\), and its off-diagonal blocks have shifted degrees
at least \(v+1\) by \S\ref{rev-period-calc-18}. Hence each
commutator with \(X\) has shifted degree at least
\(\min(a+1,\ell+v+1)=a+1\). Its pairing with the shifted
ordinary lattice has degree at least \(2a+1\), which proves
invariance on the full projector. The field multiplier \(Y\)
translates both chains and commutes with \(X\), hence also
preserves this projector. Moving the projector past these
operators proves equality with the raw Bessel coefficient
at every needed product, in particular \(D_2(\upsilon')Y^{-1}\).
Here one must keep the operator \(\mathcal V_b(Y^{-1})\)
in full on the enlarged space.

The shifted law gives the two sets of cells above with
\(w=v\). On each cell the first diagonal block of \(X\) in
the \(Y\)-basis is \(M_Z\), so the two ordinary laws cancel
on \(H_2\), also after conjugation by \(C\) in the dual.

After the original upper correction, any first split diagonal
\(D_1(q_Z)\) with \(q_Z\notin U^a\), multiplied by any upper
representative, has a first nonzero upper triangular digit
with zero bottom-right entry. A diagonal digit and an upper
digit cannot cancel. For this vanishing test replace each
factor by its exact \(E_x\)-split lift. The diagonal error has
degree at least \(\ell+v=a\) and the upper error at least
\(b+e=a\). Since \(H\) acts by scalars on \(\mathcal V_b\),
these changes multiply the trace by a nonzero scalar. The
conjugation test of step~(4) on the exact lifts therefore
annihilates every trace in the \(P_L\)-mean. The singleton at \(q_Z=1\)
has value one. This gives the original nonzero denominator.

In the dual apply \S\ref{rev-period-calc-18} exact upper removals before the finite calculation. Put \(V_2=n(p_2+p_Z)\), \(P=N_0V_2\) and \({\upsilon}'=V_2 M_{q_0}V_2^{-1}\) for \(q_0\in U_{E_Z}^{\ell}\). The source argument is the lower split diagonal \(D_2({\upsilon}')Y^{-1}\); the left scalar is the \S\ref{rev-period-calc-18} upper expression for \(x_2,Z\). Cyclically the Bessel trace is \(\tr(\mathcal V_b(Y^{-1})P_L\mathcal V_b(D_2({\upsilon}')))\). Ordering the two last factors this way is essential. One has exactly
\[
 n_+(tN_0)D_2({\upsilon}')=1+W+W\sigma,\qquad
 W=N({\upsilon}'-I)N_0^{-1}+t N_0 {\upsilon}'N_0^{-1}.
\]
Here \(N_0\) is a real quadratic matrix translating by \(e\): \(N\) has a nonrational normalized leading digit. If \(v_P(t)<{\ell}\), the first nonzero K-semilinear digit has precisely this grade. It cannot be removed by conjugation by a coset representative \(1+C\sigma\) with \(v_E C\ge b\). Indeed the approximant-field endpoint has its first relative Frobenius displacement at \(s\); any commutator with the original-minus-approximant error starts at \(b+e=a\). Thus conjugating the endpoint creates no off-K-linear digit before \(b+s={\ell}\), and conjugation of the existing digit by a positive principal increment preserves its first grade. Since $v_P(t)<\ell=a-v\le a-\lceil e/2\rceil=j$, no such coset yields a member of \(J\). The induced trace vanishes.

For the remaining terms write \(w\in\pp_{KE_Z}^{\ell}\) with \(\Tr_{KE_Z/E_Z}w=q_0-1\). We use the exact lift
\[
                    tN_0=(P M_w P^{-1}-N({\upsilon}'-I)N_0^{-1})N_0({\upsilon}')^{-1}.
\]
It is real by its trace condition. Furthermore \(t\) is of degree at least \({\ell}\) and agrees with an \(E_x\)-multiplier modulo \(P^a\): normalized \(N\) differs from a multiplier only from grade \(e\), \(N_0\) likewise, and the conjugator \(V_2\) has relative grade at least \(v\). The \(E_Z\)-multipliers of depth \({\ell}\) differ from the \(E_x\)-lifts by degree at least \({\ell}+v=a\). Consequently these are admissible upper lifts; varying the trace-zero part of \(w\) is bijective on the remaining upper digits, since all scalar factors are fixed units on the leading digit and conjugation by \(P\) preserves the normalized quadratic chain. The surviving induced trace is exactly
\[
                  \tr\mathcal V_b\bigl(Y^{-1}P(1+w+w\sigma)P^{-1}\bigr).
\]
No conjugation of \(Y\) out of the type is being performed here.

There are \(q^v\) choices of \(q_0\bmod U_{E_Z}^a\).
Over each one there are \(q^v\) choices of \(w\) modulo
\(\pp_{KE_Z}^a\), since trace onto the ground plane is
surjective on every grade. For fixed \(q_0\) the difference of
two lifts is a trace-zero increment, hence in \(E_Z\) in
characteristic two. The formula for \(tN_0\) preserves its
order after division by \(N_0\). Thus these are precisely the
surviving upper cells, each counted once. We may take the
trace condition as an exact equality by lifting the last
discarded digit and all the following ones.

Put \(g=n_X-n_*\) and \(h=p_X-p_*\).
We perform the spectral change of variable in the approximant
field before passing to the test coordinates. At depth
\(b=a-e\) transporting a conjugator directly from the test
coordinates would guarantee only \(b+v=a-(e-v)<a\).

To compare ordinary characters on the surviving early interior cells,
retain the notation of \S\ref{rev-period-calc-18} and the near-elliptic trace. Write \(e/2<v<e<a,\ \delta=e-v,\ {\ell}=a-v,\ {\ell_0}=a-e\), and use automorphic period-two degrees. Put
\[
 \begin{gathered}
 L=K[x],\qquad n=g/T+(h/T)x,\qquad Q=(M+w_0x)/T,\\
 A=Q+n=m+lx,\qquad b=A^\sigma,\qquad s=A+b=s_0+s_1 x .
 \end{gathered}
\]
Thus \(v_E(n)=v_E(s)=e, v_E(Q)=v_E(A)=v\); \(m,l\) are the \emph{total} \(K\)-coefficients of the divided defect,
with \(M=n_*+n_Z,\ w_0=p_*+p_Z\).
Write hats for the coefficientwise lift \(x\mapsto Z\) on quadratic power coordinates and \(\partial_x=[x],\partial_Z=[Z]\). As matrices \(X=x+T n\partial_x,\ Z=x+TQ\partial_x\). Let \(\mathcal A=N_0 V_2\) be the rational matrix in the early-interior dual, \(N_0=M_{g/T+(h/T)X}+M_{g^\sigma/T+(h^\sigma/T)X^\sigma}\), \(V_2=n(p_2+p_Z)\). The upper projector is multiplied on the left of \(D_2({\upsilon}')\) as required by the cyclic trace.

Let \(W\in\pp_L^\ell\) be the unique coefficient lift
back from \(w\), so \(\widehat W=w\). This is the new field
coordinate. The earlier matrix denoted by \(W\) is
\(\mathcal A M_{\widehat W}\mathcal A^{-1}\).
The two powers \(1,x\) have distinct valuation parities,
as do \(1,Z\), so the additive coordinate map is an isometry
even for inseparable fields. It commutes with the unramified
involution. Put
$B=A^{-1}(1+W+W\sigma)$ and $\upsilon=1+\Tr_{L/E}W$.
Thus
\[
 (1+W+W\sigma)^{-1}=(1+W^\sigma+W\sigma)M_\upsilon^{-1}
\]
by multiplication in the semilinear algebra. The determinant and trace of $B$ over
$L^{\langle\sigma\rangle}$ are $(1+\Tr W)/N A$ and
$\Tr((1+W)/A)$. A multiplier $p/A$, with $p=1+u$,
has these same invariants exactly when
\[
 Np=1+\Tr W,\qquad
 bu+Au^\sigma=bW+AW^\sigma.
\]
Indeed the second equation gives $W-u=A t$ with
$t\in L^{\langle\sigma\rangle}$, and then the first gives
$t=Nu/s$. The map $u\mapsto u+(A/s)Nu$ on $\pp_L^{\ell}$ is
an isometry: the difference of its norm terms at $u,u'$ has
valuation at least $v_E(u-u')+{\ell}-\delta$. Since ${\ell}>\delta$, successive
substitution gives an inverse on every finite quotient and a
measure-preserving inverse on the full ideal. Consequently
the surviving \((q_0,t)\) give all \(\widehat p\) in
\(U_{KE_Z}^{\ell}/U_{KE_Z}^a\) once. In particular
\(q_0=\widehat\upsilon=\widehat{Np}\). The norm
\(N\widehat p\) in the test label will require a correction.

To conjugate $B$ to $p/A$, put $S_0=1+c\sigma$ with
\[
 c=\frac{W}{1+W+(A/b)p^\sigma}.
\]
The denominator has valuation $\delta$, since $1+A/b=s/b$ and the
other terms have valuation at least ${\ell}$. Thus $v_E(c)\ge {\ell_0}={\ell}-\delta$.
Substitution of the displayed value of $c$ makes the $\sigma$ coefficients in $B S_0$ and $S_0(p/A)$ equal.
For its linear coefficient, the common characteristic polynomial at
$p/A$ gives
\[
 (p+1+W)\bigl(1+W^\sigma+(b/A)p\bigr)=NW.
\]
Substitution of $c^\sigma$ proves the linear coefficient, including
$W=0$. Hence $S_0$ belongs to $1+P_B^{{\ell_0}}$ and is an admissible
conjugator.

Write $Y^{-1}=(1+E_0)A^{-1}$. Since
$Y-A=l(X-x)$ has degree at least $v+e$, the $K$-linear map $E_0$
has degree at least $e$. After conjugation the correction relative
to $Y^{-1}p$ is $1+\Delta(1+E_0)^{-1}$ with
\[
 \Delta=S_0^{-1}E_0 S_0-E_0=S_0^{-1}[E_0,c\sigma].
\]
The commutator is semilinear of degree at least $e+{\ell_0}=a$.
The semilinear part of $S_0^{-1}$ has degree at least ${\ell_0}$, so the
linear part of $\Delta$ has degree at least $e+2{\ell_0}$.
Consequently the correction belongs to the ordinary subgroup.
For its character, $\tr_F(x\Delta)=0$ by cyclicity,
as $S_0$ commutes with $x$. Semilinear operators have zero
$F$-trace after multiplication by a $K$-linear operator. In the
remaining linear trace, replacing $x$ by $X$ costs degree $e+1$,
and replacing $1$ by $(1+E_0)^{-1}$ costs degree $e$ against $X$
of degree one. Both errors have degree at least
$(e+2{\ell_0})+(e+1)=2a+1$. The ordinary character is therefore trivial
on this correction. Finally the coefficientwise lift of $p$ to the
$X$-field differs from $p$ in degree at least ${\ell}+e\ge a$, so $p$
belongs to $D^\times H_K$. This retains the type value $\Lambda_0(p)$
in the conjugated integral.

The input perturbation \(D_W=\mathcal A M_{\widehat W}\mathcal A^{-1}-M_W\) has degree at least \({\ell}+v=a\) (\(\mathcal A\) differs relatively from a rational approximant multiplier in degree \(v\)). It adds exactly the ordinary exponent \(\Tr_{K/F}\tr(X D_W M_{\upsilon}^{-1})\). Indeed the linear part of \((D_W+D_W\sigma)(1+W+W\sigma)^{-1}\) is \(D_W M_{\upsilon}^{-1}\). The left \(Y^{-1}\) conjugation does not affect the trace because it commutes with \(X\).

For the interior side apply
Lemma~\ref{lem:period-equal-rank-angular-cells} directly
over \(K\), with the actual coefficients \(X,Z\) there.
Their leading norms agree, the two centres are \(TY\)
and \(T\widehat A\) of order \(v+2\), and \(j_{\rm d}=\ell\).
In \eqref{eq:period-angular-dual-summand} take
\(\mathsf U_Z=M_{\widehat p}\), with \(\mathsf U_X\)
its coefficient lift. The trace correction combines with
\(\lambda_0(p^{(X)})\) to evaluate the interior type at
\(V M_{\widehat p}V^{-1}\), since the multiplier quotient
belongs to \(1+P_K^a\). For the other phase the second row of
\[
       mI+lM_X+Tl^2 n(p_Z)
\]
is the second row of \(M_{\widehat A}=mI+lM_Z\),
as \(p_X+p_Z=Tl\). The isolated \(21\)-entry of
\(mI+lM_X\) is \(l\). Thus the upper exponent in that
formula is exactly \(T\partial_Z(\widehat A(1+\widehat p^{-1}))\)
before the trace from \(K\). No norm-lift condition on
the source label is used.

The source output-lift difference is \(D_p=M_{\widehat p}-M_p\) of degree at least \(a\) and contributes \(\Tr_{K/F}\tr(X D_p M_p^{-1})\). The arithmetic source uses \(V M_{\widehat p}V^{-1}\), \(V=n(p_X+p_Z)=V^{-1}\). The exact identity of the saturated calculation gives
\(V M_{\widehat p}V^{-1}-M_{\widehat p}=(p_X+p_Z)[Z]\widehat p\,(I+p_XE_{12})\).
This switch and the difference from the \(X\)-field lift are of grade at least \(v+{\ell}=a\). Pairing with \(X\) after division by that field lift has zero trace, by
\(\tr[(I+p_XE_{12})X M_{p^{(X)}}^{-1}]=0\) where \(p^{(X)}\) is the coefficientwise lift of \(p\) to the \(X\)-field. Multiplying two ordinary errors has grade at least \(2a\) before pairing with \(X\). Thus the conjugated label equals the one calculated here. The test norm error contributes \(\tr(Z M_{N\widehat p/\widehat {\upsilon}-1})\). All these factors are ordinary with precisely the indicated original coefficients. It remains to compare these exponents together with the upper terms
\[
     T\partial_Z((\widehat A\widehat W+\widehat b\widehat W^\sigma)/\widehat {\upsilon}),
       \qquad T\partial_Z\Tr(\widehat A(1+\widehat p^{-1})).
\]
The first is the complete physical upper term.

To check it set \({\upsilon}'=V_2 M_{\widehat {\upsilon}}V_2^{-1}\). The left upper digit is
\[
 U=\big(\mathcal A M_{\widehat W}\mathcal A^{-1}-N({\upsilon}'-1)N_0^{-1}\big)N_0({\upsilon}')^{-1}.
\]
The lower row of \(NV_2\) is the lower row of multiplication by \(\widehat n+c_1\), \(c_1=N(h)/T\); this follows from \(p_X+p_2+p_Z+p_Z=h^\sigma\). The lower row of \(N_0V_2\) is the lower row of multiplication by \(\widehat s\). Consequently \(T[U]_{21}=T\partial_Z((\widehat n^\sigma\widehat W+\widehat n\widehat W^\sigma+c_1\Tr\widehat W)/\widehat {\upsilon})\). Adding \S\ref{rev-period-calc-18} exterior \(T\partial_Z((\widehat Q+\widehat s+c_1)(1+\widehat {\upsilon}^{-1}))\) gives the claimed first term exactly.

To compare the two exponents, put \(R=[x]u\), \(B_1=[x]W\), and \({\Delta_Q}=T\widehat Q\). Lifting a product from \(x\) to \(Z\) introduces exactly \({\Delta_Q}[x]f[x]g\). In particular \(N\widehat p=\widehat {\upsilon}+{\Delta_Q} N R\). By lifting the spectral trace identity as well one finds that the arithmetic upper argument minus the physical one, before applying \(T\partial_Z\), is
\[
 \frac{{\Delta_Q}}{\widehat {\upsilon}+{\Delta_Q} NR}\left(
    \Tr(l^\sigma(R+B_1))+
       \frac{NR}{\widehat {\upsilon}}(\widehat s+\widehat A\widehat W^\sigma+\widehat b\widehat W)\right).
\]
The second summand including the prefactor has degree at least \((v+2)+(2{\ell}-2)+e=2a+\delta\). For the first one, \(R+B_1=[x]((A/s)Nu)\), giving \(\Tr(l^\sigma(R+B_1))=\partial_x[(d_0/(Ts))Nu]\), where \(d_0=T\Tr(l^\sigma m)=T(ms_1+ls_0)\in F\). Its degree is at least \(v-1+2{\ell}-1\), since \(v_E(d_0)\ge e+v+1\). Including \({\Delta_Q}\) gives degree at least \(2a\), as required for invisibility under \(T\partial_Z\) and \(\psi_a\).

For the ordinary terms first isolate the rational \(x\)-part of \(X\). Multiplying \(M_{\widehat p}=M_p+D_p\) and its unramified conjugate, then cyclically pairing the result with \(xM_{\upsilon}^{-1}\), gives
\[
 \Tr_{K/F}\tr(xD_p M_p^{-1})=
 \tr\big(x(M_{\widehat {\upsilon}}-M_{\upsilon}+M_{{\Delta_Q} NR})M_{\upsilon}^{-1}\big)
                                                       \pmod{T^{a+1}}.
\]
Here \(x\) commutes with the approximant multipliers, and each product of the two \(D_p\)'s has degree at least \(2a\). The test norm term cancels exactly the displayed \(M_{{\Delta_Q} NR}\) term to character precision: the test uses \(Z\) in place of \(x\), at a cost of \(v+1\); the increment has degree at least \(2{\ell}+v\), their sum is \(2a+1\). Replacing the unit denominator \(M_{\upsilon}^{-1}\) by \(M_{\widehat {\upsilon}}^{-1}\) costs \(a\). The remaining displayed term is the input ordinary term with \(x\) and \(M_{\widehat W}-M_W\).

Against \(X-x\), of degree \(e+1\), these same simple input and output terms agree individually to precision after subtraction: \(D_p-(M_{\widehat W}-M_W)\) has degree at least \(2{\ell}-\delta+v\) because \(v_E(u-W)\ge2{\ell}-\delta\). The total degree is at least \(2{\ell}-\delta+v+e+1=2a+1\). Changing \(M_p^{-1}\) to \(M_{\upsilon}^{-1}\) costs a further \({\ell}\) on the already ordinary perturbation; again the degree exceeds \(2a\).

The only remaining term comes from the conjugation by \(\mathcal A\). In the \(Z\)-power coordinates \(\mathcal A=M_{\widehat s}+d_0\partial_Z\), and \(J=[\mathcal A,Z]\mathcal A^{-1}\) has degree at least \(v+1\) and trace zero. Direct multiplication gives \(\tr(XJ)=0\), since its numerator is \(d_0((n_X+n_Z)s_1+(p_X+p_Z)s_0+d_0)=0\). Further, \(x^2=p_x x+n_x\) and \(X=x+T n\partial_x\) give \(\tr(XJx)=T\tr((x+p_x)n\partial_x J)\) of degree at least \(e+v+3\). The term to discard is \(\Tr_{K/F}(B_1\tr(XJ M_{\upsilon}^{-1}))\); only the \(x\)-coefficient of \({\upsilon}^{-1}\) can contribute. That coefficient is \(\Tr(B_1)/N_{E/F}({\upsilon})\), so this last trace has degree at least \(2{\ell}-2+e+v+3>2a\). This proves equality of every remaining phase.

For each surviving cell the output is \(Y^{-1}M_p\) with the
proved ordinary corrections. Its approximant-field Frobenius gap
is exactly \(\delta=e-v\), since \(v_E(p-1)\ge {\ell}>\delta\).
The near-elliptic trace identity just obtained is consequently
\((-1)^v q^\delta\) times the field value and its ordinary correction. The original has its single nonzero cell.
In the dual, the \(q^{-e}\) upper projector turns this trace
coefficient into \((-1)^v q^{-v}\). The allowed lift of \(W\) and
\(u\mapsto W=u+(A/s)Nu\) each preserve all finite cells and
their Haar masses; the coefficientwise hat carries these same
additive lattices to the test field. The normalization is
\(q^{-v}=(q^2)^{-v/2}\) on the \(q^{2v}\) cells. With the
norm correction just proved, this is precisely the sum
\(G_{-,K}\) of \eqref{eq:period-equal-rank-local-coefficient}
over \(K\). At the test endpoint the unramified restriction
factor is \((-1)^{v+2}=(-1)^v\), and
\(N_{KE_Z/E_Z}(T\widehat A)=T^2 N_{KE_Z/E_Z}\widehat A\).
The source endpoint is \(TY\). The common normalization above with \(w=v\) gives on both sides
\[
 \begin{aligned}
 &q^{(8a-4-2v)(1/2-z)}
       \omega_\pi(T)^{2a-1}\omega_\tau(T)^{4a-2}\\
 &\hspace{2em}{}\cdot\lambda_0(Y)^{-1}
   \vartheta_\tau(N_{KE_Z/E_Z}\widehat A)^{-1}
                   (-1)^vG_{-,K}.
 \end{aligned}
\]
This proves the complete comparison on \(e/2<v<e\), including
inseparable test polynomials. \S\ref{rev-period-calc-18} and the saturated calculation
therefore cover the entire equal-leading range of \S\ref{rev-period-calc-13}.

For a lower scalar transfer of Swan \(h<a\), replace \(X,x\) by
\(X+T^a c_\mu,x+T^a c_\mu\). The determinant on \(1+P^a\)
linearizes: the trace has depth \(\ge\lceil a/2\rceil>h/2\)
and higher determinant terms have depth \(\ge a>h\).
Put \(\rho=T^ac_\mu\in T\OO_F\). On the \(E\)-linear subgroup
replace \(\chi_E\) by \(\chi_E(\mu\circ N_{E/F})\), since
\(\det_F=N_{E/F}\det_E\). On \(\mathcal C\) the new character is
\(\Lambda_{0,\mu}(t)=\Lambda_0(t)\mu(N_{K/F}(\det_K t))\).
On \(U_{KE}^{\lfloor n/2\rfloor+1}\subset\mathcal C\) the
two added characters both equal \(\mu\circ N_{KE/F}\).
The difference \(\beta-\gamma\) is unchanged, so the match on
the fixed principal units persists. Proposition~\ref{rev-period-shift}
also transports the omitted weight and the uniformizer value.
The simultaneous change of power bases uses \(n(\rho)\) on
the two planes, since \(g_{x+\rho}(X+\rho)=g_x(X)\). It preserves
the upper character, and the determinant twist is trivial on
the upper unipotent group. In the polynomial description the change to the
constant-coefficient defect is \(T^a c_\mu\) times the
linear-coefficient defect, in strictly higher degree. This
preserves \(e\). Recompute \(v\) for the shifted generator and use
the result in its range. On the Weil side ordinary induction
from the unramified quadratic commutes with scalar twist. This proves
all lower transfers for the aligned period-two family; integral
tests at \(h\ge a\) are already treated directly in \S\ref{rev-period-calc-13}.
\end{proof}

\begin{theorem}[Comparison on the period-two stratum]\label{rev-period-complete}
Let $K/F$ be unramified quadratic and let $\Pi$ be a rank-two
supercuspidal over $K$ with trivial unramified self-twist group and
Frobenius orbit of size two. Put
$\pi=\operatorname{ind}^{\rm alg}_{K/F}\Pi$ and
$\Sigma=\Ind_{W_K}^{W_F}\rec_{2,K}(\Pi)$.
Then $(\pi,\Sigma)$ satisfies \eqref{eq:matching-relation} for every
character and every generic quadratic test, including the dual identities.
\end{theorem}
\begin{proof}
\emph{Reduction to the minimum.}
Choose a scalar twist from \(F^\times\) of minimum break.
Proposition~\ref{rev-period-shift} identifies the corresponding
interior twist, and the twist laws transfer the inverse twist to the
test. The rank-two classification over \(K\) gives
\(\Pi=\Pi_0\otimes(\xi\circ\det_K)\) for this representative,
where \(\Pi_0\) is scalar-minimal over \(K\).
Its unramified self-twist group is trivial, hence
\(r_0=\Sw(\Pi_0)\) is positive and odd. The source break is
\(\max\{r_0/2,\Sw(\xi)\}\).

\emph{Integral minimum.}
Here \(m=\Sw(\xi)>r_0/2\). Its leading residue must lie outside
\(k\), since otherwise a norm pullback from \(F\) would cancel
the top digit and lower the break. This is exactly
Definition~\ref{def:integral-quartic-pairs}(2).
Proposition~\ref{prop:period-two-gj-descent} and
Corollary~\ref{cor:unramified-quadratic-exhaustion} give the
character and unramified quadratic tests. For a scalar-minimal
ramified test of Swan conductor below \(2m\) use
Proposition~\ref{rev-period-prop-9}. Proposition~\ref{rev-period-prop-10}
covers the higher minimal and all nonminimal ramified tests.

\emph{Half-integral minimum.}
Proposition~\ref{rev-period-scalar} gives the character tests, and
Proposition~\ref{rev-period-extraction} identifies the field
characters. If the leading residue lies outside \(k\), use
Propositions~\ref{rev-period-prop-4} and~\ref{rev-period-prop-5}
below and above the source break for unramified quadratic tests.
For scalar-minimal ramified tests use
Proposition~\ref{rev-period-prop-6} below the break and
Proposition~\ref{rev-period-prop-7} at or above it, with the
interior comparison of Proposition~\ref{rev-period-resultant}.
Proposition~\ref{rev-period-prop-8} restores arbitrary scalar twists.

For rational leading residue and cuspidal residue type, apply
Propositions~\ref{rev-period-prop-11}, \ref{rev-period-prop-14}
and~\ref{rev-period-prop-15}. Here is the reduction for a
nonminimal ramified test of scalar twisting Swan \(h<a\).
Transfer its twisting character \(\chi\) to the quartic side.
Replace \(X\) by \(X+T^a C_\chi\), still a uniformizer of the
same field \(E\). On \(1+\frP^a\) the determinant linearizes:
the trace has \(F\)-valuation at least \(\lceil a/2\rceil>h/2\),
and terms of degree at least two have valuation at least \(a>h\).
On \(\GL_2(\OO_E)\) replace \(\chi_E\) by
\(\chi_E(\chi\circ N_{E/F})\), keeping \(\sigma_f\) unchanged.
This multiplies the two missing weights by the restriction of the
same \(\chi\circ N_{D_0/F}\) that twists the interior label.
The principal and uniformizer alignments also persist by the
determinant identity on \(D_0^\times\). The shifted pair therefore
has the required repeated presentation for the remaining minimal
test. The case \(h\ge a\) is included in
Proposition~\ref{rev-period-prop-11}.

For positive derived Swan conductor,
Proposition~\ref{rev-period-prop-13} treats different breaks or
leading residues. In particular a nonminimal ramified test has
\(h\ge t_0\), since a smaller scalar twist preserves the minimal
odd Swan \(2t_0-1\). For \(h\ge a\) use its integral-break
calculation, and for \(h<a\) transferring the twist to the source
leaves a minimal test with \(t_0<a\). With matching data, if a rational companion
persists through the ordinary cutoff, use
Proposition~\ref{rev-period-prop-21}. Its ordinary range is
also computed in Proposition~\ref{rev-period-prop-16}.

Otherwise put \(e=d-2<a\) and let \(v\) be the valuation of the
test polynomial at the rational companion divided by \(T\).
For \(2v\le e\) we have \(1\le v<a\), so
Proposition~\ref{rev-period-prop-18} applies. For \(2v>e\) use
Proposition~\ref{rev-period-prop-22}, which includes both
\(v<e\) and \(v\ge e\). The degree-three endpoint is computed
in Proposition~\ref{rev-period-prop-17}.

Finally Proposition~\ref{prop:unramified-candidate-bijection}
gives the determinant, and Lemma~\ref{rev-all-normalizations}
gives the dual identities and the non-supercuspidal tests.
\end{proof}

\chapter{Irreducible inertia at odd minimal Swan conductor}\label{part:odd-inertia}

Let $s$ be the odd minimum Swan conductor. The inverse Fourier
transform has odd rank $|4-s|$, and its tame inducing datum is a
character. We describe both directions of the construction and prove
that they are inverse in Theorem~\ref{thm:odd-fourier-bijection}.
Theorems~\ref{rev-odd-scalar-comparison} and
\ref{rev-odd-quadratic-comparison} give the two factor comparisons.

\section{The odd Fourier construction and its arithmetic normalization}\runningguide{Part \thepart\quad\S\thesection\qquad The odd Fourier construction and its arithmetic normalization}
\label{sec:fourier}

\subsection{Construction and inversion at odd Swan conductor}

\subsubsection{Minimal types of odd Swan conductor}

For an equal-characteristic local field $E$ with residue field $k$,
and $u\in E$, write $\AS_{\Psi,E}(u)$ for the rank-one
Artin--Schreier Weil quasi-character.  Under reciprocity its unit
evaluation, in this convention, is
\begin{equation*}
 \AS_{\Psi,E}(u)(z)
       =\Psi\bigl(\Res_E(u\,dz/z)\bigr),\qquad z\in E^\times.
\end{equation*}
The finite-character and reciprocity normalization in this definition
must also be used in the Fourier kernel.

\begin{definition}[Minimal types at odd Swan conductor]
\label{def:odd-Fourier-data}
Let \(s_\Sigma\) be a positive odd integer, let \(E=k((u))\) contain \(F\) with \(v_E(T)=4\), and let \(\beta\) have valuation \(-s_\Sigma\). Set

\[
 j_\Sigma=(s_\Sigma+1)/2.
\]

The field quasi-character \(\xi_{\mathrm{odd}}\) of the minimal type has the restriction

\begin{equation}
\xi_{\mathrm{odd}}(1+x)
 =\psi_F\!\left(\Tr_{E/F}(\beta x)\right)
 =\Psi\!\left(\Res_E
            (\beta x\,dT/T)\right),
 \qquad x\in\pp_E^{j_\Sigma}.
 \label{eq:odd-type-ordinary}
\end{equation}

For an inseparable extension the algebraic trace and \(dT\) both vanish, so the displayed equality still holds.

Let \(\mathfrak A\) be the hereditary order of the \(\OO_E\)-lattice chain in \(\End_F(E)\), and let \(\frP\) be its radical. The corresponding one-dimensional extended minimal type is

\[
 J=E^\times(1+\frP^{j_\Sigma}),\qquad
 \Lambda(e(1+X))
   =\xi_{\mathrm{odd}}(e)
       \psi_F\!\left(\tr_F(\beta X)\right).
\]

Write
\[
 \pi=\cInd_{J}^{\GL_4(F)}\Lambda.
\]
Relation \eqref{eq:odd-type-ordinary} gives compatibility on the intersection of the two factors of \(J\).
Set \(b=T\beta\), \(e_{\mathrm{FT}}=|4-s_\Sigma|\), and
\begin{equation}
 B=\begin{cases}k((b)),&s_\Sigma<4,\\ k((b^{-1})),&s_\Sigma>4.\end{cases}
 \label{eq:fourier-base-field}
\end{equation}
Define \(\xi_{\mathrm{FT}}=\xi_{\mathrm{odd}}\AS_{\Psi,E}(-\beta)\) and
\[
 R=\Ind_{W_E}^{W_B}\xi_{\mathrm{FT}}.
\]
\end{definition}

\begin{lemma}[Exhaustion of the odd quartic types]
\label{lem:quartic-odd-type-exhaustion}
A quartic supercuspidal representation of odd Swan conductor $s$
is compactly induced from an extended simple character of
Definition~\ref{def:odd-Fourier-data} with $s_\Sigma=s$.
Conversely each such type has Swan conductor $s_\Sigma$.
\end{lemma}
\begin{proof}
Take a maximal simple type in $\pi$, with underlying stratum
$[\mathfrak A,n,0,\beta]$ and field $E=F[\beta]$.
The maximality of $\mathfrak A\cap\End_E(F^4)$ gives
$e(\mathfrak A)=e(E/F)$: its lattice chain is obtained from an
$\OO_E$-lattice by multiplication by the successive powers
of $\pp_E$. Lemma~\ref{lem:quartic-analytic-swan-depth} now gives
$s=4n/e(\mathfrak A)$.
As $e(E/F)$ divides four, odd $s$ forces $e(E/F)=4$ and $n=s$.
Thus $E/F$ is totally ramified quartic, $F^4$ is an $E$-line,
and $v_E(\beta)=-s$. The residue extension is trivial and
$\gcd(s,4)=1$, so $\beta$ is minimal over $F$
\cite[(1.4.14)--(1.4.15)]{BK}.

Let $\frP$ be the radical of the order of the $E$-ideal
chain. In the minimal case the definitions
\cite[\S\S3.1--3.2]{BK} give
\[
 H^1=J^1=U_E^1(1+\frP^{(s+1)/2}),
 \qquad \boldsymbol J=E^\times(1+\frP^{(s+1)/2}).
\]
The Heisenberg representation is therefore the simple character
itself. Its restriction to $1+\frP^{(s+1)/2}$ is the trace
character of $\beta$. The residual group of the maximal type is
$k_E^\times$, so the extended type has dimension one.
Restrict its character to $E^\times$ to obtain
$\xi_{\mathrm{odd}}$. On the intersection with the congruence
group this restriction is exactly \eqref{eq:odd-type-ordinary}.
Since $E=k((u))$ for any of its uniformizers $u$, the group and
character are those of Definition~\ref{def:odd-Fourier-data}.
Compact induction from the extended maximal simple type recovers
$\pi$ by \cite[(6.2.2)--(6.2.3)]{BK}; for the maximal-subfield
case used here see also \cite[Theorem~2.6, proof, Step~1]{PaSt08}.
Conversely the same conductor formula on the period-four chain gives
Swan conductor $s_\Sigma$ for the type in that definition.
\end{proof}

\begin{lemma}
\label{lem:fourier-tame-extension}
For the data of Definition~\ref{def:odd-Fourier-data}, the extension
$E/B$ has degree $|4-s_\Sigma|$ and is tamely ramified.
This assertion does not require the extension $E/F$
to be separable.
\end{lemma}
\begin{proof}
Put $s=b$ or $b^{-1}$ as in \eqref{eq:fourier-base-field}, and let
$e_{\mathrm{FT}}=|4-{s_\Sigma}|$.  Write $s=a_0u^{e_{\mathrm{FT}}}(1+uh(u))$, with $a_0\in k^\times$
and $h(u)\in k[[u]]$.  Since $e_{\mathrm{FT}}$ is odd, Hensel's lemma gives
$v(u)\in1+uk[[u]]$ with $v(u)^{e_{\mathrm{FT}}}=1+uh(u)$.  The element
$w=uv(u)$ is a uniformizer, and $s=a_0w^{e_{\mathrm{FT}}}$.  Hence
$E=k((w))$, $B=k((w^{e_{\mathrm{FT}}}))$, and $X^{e_{\mathrm{FT}}}-s/a_0$ is Eisenstein and
separable.  This proves the degree and tame ramification.
\end{proof}

\begin{lemma}[The inducing quasi-character]
\label{lem:odd-inducing-conductor}
For the data of Definition~\ref{def:odd-Fourier-data},

\[
 \Sw_E(\xi_{\mathrm{odd}})<s_\Sigma,
 \qquad
 \Sw_E(\xi_{\mathrm{FT}})=s_\Sigma.
\]
\end{lemma}
\begin{proof}
If \(x\) is in \(\pp_E^{s_\Sigma}\), then \(\beta x\) is integral. For any integral element \(y\) of a totally ramified degree-four extension with residue field \(k\), its multiplication operator on \(\OO_E/T \OO_E\) has four successive one-dimensional quotients, all with scalar \(\bar y\). Its trace is consequently \(4 \bar y=0\). Hence

\[
 \Tr_{E/F}(\OO_E)\subset T\OO_F.
\]

The trace calculation does not use separability. Since \(s_\Sigma \ge j_\Sigma\), \eqref{eq:odd-type-ordinary} makes \(\xi_{\mathrm{odd}}\) trivial on \(U_E^{s_\Sigma}\).

Write \(\beta=a u^{-s_\Sigma}+\cdots\), with \(a\) nonzero in \(k\). The reciprocity formula for the Artin--Schreier character gives, on \(1+c u^{s_\Sigma}\), the value \(\Psi(-a c)\). The integer \(s_\Sigma\) is odd, so its image in \(k\) is one. This character is nontrivial for some \(c\), and is trivial on \(U_E^{s_\Sigma+1}\). Its Swan conductor is therefore exactly \(s_\Sigma\). Multiplication by the strictly lower-conductor character \(\xi_{\mathrm{odd}}\) cannot cancel this last restriction.
\end{proof}

\begin{proposition}[The odd Fourier construction]
\label{prop:odd-fourier-construction}
For the data of Definition~\ref{def:odd-Fourier-data}, \(\pi\) is irreducible and supercuspidal. The extension \(E/B\) is totally tamely ramified of degree \(e_{\mathrm{FT}}\), and \(R\) has rank \(e_{\mathrm{FT}}\), Swan conductor \(s_\Sigma\), and irreducible restriction to inertia. For \(q=2^f\), put
\[
 \mathfrak c_{s_\Sigma}
    =-(-1)^{f((s_\Sigma+4)^2-1)/8}q^{-1/2}.
\]
The Weil representation
\begin{equation}
 \Sigma=\unr_F(\mathfrak c_{s_\Sigma})
                  \mathcal F_{s_\Sigma}(R)
 \label{eq:odd-candidate}
\end{equation}
has rank four, Swan conductor \(s_\Sigma\), and irreducible inertia. These conclusions allow \(E/F\) to be inseparable.
\end{proposition}
\begin{proof}
Since \(\gcd(4,s_\Sigma)=1\), the element \(\beta\) is minimal and generates \(E/F\). The character on \(J\) in Definition~\ref{def:odd-Fourier-data} is well-defined: compatibility on the intersection is \eqref{eq:odd-type-ordinary}; multiplication errors lie in \(\beta \frP^{2j_\Sigma}=\frP\), whose trace lies in \(T \OO_F\); and \(E^\times\) normalizes the ordinary character because it commutes with \(\beta\). The local compact-induction theorem for minimal simple types \cite{BK} supplies its supercuspidal representation, independently of any Langlands correspondence.

 The valuation of \(b\) is \(4-s_\Sigma\). The proof of Lemma~\ref{lem:fourier-tame-extension} identifies the extension \(E/B\) as totally tame of the indicated odd degree.

After an unramified extension and a change of uniformizer, write the chosen uniformizer of \(B\) as \(a w^{e_{\mathrm{FT}}}\). The tame conjugates of \(\xi_{\mathrm{FT}}\) have, on \(U_E^{s_\Sigma}/U_E^{s_\Sigma+1}\), the distinct coefficients

\[
 c\zeta^{-s_\Sigma},\qquad \zeta^{e_{\mathrm{FT}}}=1.
\]

They are distinct because \(\gcd(s_\Sigma,e_{\mathrm{FT}})=\gcd(s_\Sigma,4)=1\). Mackey's criterion therefore proves irreducibility on inertia. Tame, totally ramified induction preserves the Swan conductor: equivalently, the Artin conductor induction formula gives \(a_B(R)=e_{\mathrm{FT}}+s_\Sigma\), and \(R\) has no inertia invariants.

We spell out the passage to Weil representations here and in the inverse. For an input irreducible on inertia, a power of Frobenius centralizes its finite inertia image and hence acts by a scalar. Remove an unramified line to make that power trivial. The resulting finite representation extends to the Galois group. Apply Laumon's equivalence to it and restore the line on the output. This is independent of the choice since two such normalizations differ by a finite constant line and the projection formula for vanishing cycles transports that line unchanged.

By \cite[Theorem~2.4.3 and \S2.5.2]{Laumon}, base change to the algebraic closure of the residue field gives the corresponding equivalence on inertia. The output thus remains irreducible on inertia and has finite inertia image. Indeed by quasi-unipotence an open normal subgroup of inertia acts unipotently, so its nonzero fixed space is the whole representation. Its rank formula is \(\operatorname{rank}+\Sw\) for \((0,\infty)\) and \(\Sw-\operatorname{rank}\) for \((\infty,\infty)\), and it preserves Swan conductor. Both ranks here are four. For \(s_\Sigma>4\), the input slope \(s_\Sigma/(s_\Sigma-4)\) is greater than one, so the functor is in its correct domain. An unramified normalization changes none of these conclusions.
\end{proof}

\subsubsection{The inverse construction at odd Swan conductor}

\begin{proposition}[Constructive inverse at odd Swan conductor]
\label{prop:odd-fourier-inverse}
Let \(\Sigma\) be a four-dimensional Weil representation of \(W_F\) with irreducible inertia and positive odd Swan conductor \(s_\Sigma\). There exist minimal type data as in Definition~\ref{def:odd-Fourier-data} whose normalized Fourier construction \eqref{eq:odd-candidate} is isomorphic to \(\Sigma\), including its arithmetic Weil action.
\end{proposition}
\begin{proof}
The unique slope of \(\unr_F(\mathfrak c_{s_\Sigma})^{-1}\Sigma\) is \(s_\Sigma/4\).
Apply the reverse transform from infinity to zero for \(s_\Sigma<4\), and from infinity to infinity for \(s_\Sigma>4\), in both cases followed by the Tate twist \((1)\). Reflection is trivial in characteristic two. This is the arithmetic quasi-inverse by \cite[Theorem~2.4.3(i),(iii)]{Laumon}, with constant lines handled as in Proposition~\ref{prop:odd-fourier-construction}. In particular its output \(R\) is irreducible on inertia, has rank \(|4-s_\Sigma|\) and Swan conductor \(s_\Sigma\). Since the rank is odd, Lemma~\ref{lem:canonical-tame-induction} makes the inducing representation a quasi-character.

Let \(b\) be the original Fourier coordinate, so \(v_E(b)=4-s_\Sigma\). Choose a uniformizer \(u\) of \(E\) and put \(j_\Sigma=(s_\Sigma+1)/2\). The group law on

\[
 U_E^{j_\Sigma}/U_E^{s_\Sigma+1}
\]

is addition under \(1+x\longmapsto x\), because \(2j_\Sigma=s_\Sigma+1\). The residue pairing therefore gives a differential \(\Omega_{\mathrm{FT}}\), of valuation \(-s_\Sigma-1\), such that

\begin{equation}
\xi_{\mathrm{FT}}(1+x)
   =\Psi\!\left(\Res_E(x\Omega_{\mathrm{FT}})\right),
 \qquad x\in\pp_E^{j_\Sigma}.
 \label{eq:odd-inverse-differential}
\end{equation}

It can be chosen as a finite sum of \(u^{-i-1}du\), with \(j_\Sigma \le  i \le  s_\Sigma\), and nonzero coefficient at \(i=s_\Sigma\).

Define the embedding of \(F\) by

\begin{equation}
\iota(T)=\frac{db}{\Omega_{\mathrm{FT}}},\qquad
 \beta=\frac{b}{\iota(T)},\qquad
 \xi_{\mathrm{odd}}
       =\xi_{\mathrm{FT}}\AS_{\Psi,E}(\beta).
 \label{eq:odd-inverse-data}
\end{equation}

Since \(4-s_\Sigma\) is odd, \(v_E(db)=3-s_\Sigma\), and hence \(v_E(\iota(T))=4\) and \(v_E(\beta)=-s_\Sigma\). A complete Laurent-series field with a series of valuation four has degree four over the subfield it generates. Moreover, the valuations of \(T\) and \(\beta\) generate the full valuation group because \(\gcd(4,s_\Sigma)=1\). Thus \(E=F[\beta]\), and \(\beta\) is a minimal element.

For \(x\) in \(\pp_E^{j_\Sigma}\), the omitted terms in replacing \(dx/(1+x)\) by \(dx\) have, after multiplication by \(\beta\), valuation at least

\[
 -s_\Sigma+2j_\Sigma-1=0.
\]

The Artin--Schreier reciprocity formula and integration by parts consequently give

\[
 \xi_{\mathrm{odd}}(1+x)
 =\Psi\!\left(\Res_E
             x(\Omega_{\mathrm{FT}}-d\beta)\right).
\]

But \(b=\iota(T) \beta\), so \eqref{eq:odd-inverse-data} implies the exact differential identity

\[
 \Omega_{\mathrm{FT}}-d\beta
        =\beta\,d\iota(T)/\iota(T).
\]

The trace-residue identity now gives \eqref{eq:odd-type-ordinary}. If \(\iota(T)\) is inseparable, both sides of that trace-residue identity vanish, so \eqref{eq:odd-type-ordinary} remains valid.

Proposition~\ref{prop:odd-fourier-construction} supplies the associated irreducible supercuspidal representation from these minimal type data.

Finally, the product \(\xi_{\mathrm{odd}} \AS(-\beta)\) is exactly the original \(\xi_{\mathrm{FT}}\), including its uniformizer value. The field \(B\), its coordinate \(b\), and the arithmetic inducing character have not changed. The resulting Fourier parameter is therefore the original \(\Sigma\), by the exact Fourier quasi-inverse.
\end{proof}

\begin{proposition}[Independence of the odd inverse construction]
\label{prop:odd-inverse-independence}
The supercuspidal representation obtained in
Proposition~\ref{prop:odd-fourier-inverse} is independent of the
uniformizer and the differential used in the Fourier formula \eqref{eq:odd-candidate}.
It is also independent of the representative of the tame inducing
pair. These assertions concern the extended type, including
its value on a uniformizer.
\end{proposition}
\begin{proof}
Keep the arithmetic inducing pair \((E,\xi_{\mathrm{FT}})\) and
the element \(b\) fixed. Recall that \(s_\Sigma=2j_\Sigma-1\). Nondegeneracy of the residue pairing shows
that two differentials representing
\eqref{eq:odd-inverse-differential} differ by a differential of
valuation at least \(-j_\Sigma\). Their corresponding images of \(T\)
therefore have the form
\[
 f_1=f_0(1+h),\qquad v_E(f_0)=4,\qquad h\in\pp_E^{j_\Sigma}.
\]
Put \(\beta_i=b/f_i\) and
\(\xi_i=\xi_{\mathrm{FT}}\AS_{\Psi,E}(\beta_i)\).
Since \(2j_\Sigma-s_\Sigma=1\), reciprocity gives
\[
 \xi_1(z)/\xi_0(z)
 =\Psi\Res_E\left(\beta_0h\,\frac{dz}{z}\right)
 \qquad(z\in E^\times).
\]
Indeed, \(\beta_1-\beta_0-\beta_0h\in\pp_E\),
and such an Artin--Schreier parameter is trivial on all of
\(E^\times\).

Choose a uniformizer \(u\) of \(E\). For either embedding
\(T\mapsto f_i\), the elements \(1,u,u^2,u^3\) form an
\(F\)-basis and an integral basis. Identify the two vector spaces
by this ordered basis. The valuation of
\(\sum_{a=0}^3u^a c_a(f_i)\) is the minimum of
\(a+4v_T(c_a)\); these four valuations have distinct residues
modulo four. Consequently the two lattice chains, their
hereditary orders, and their radicals agree. Denote the common
radical by \(\frP\), and the multiplication matrix of
\(z\) for the \(i\)-th embedding by \(M_i(z)\).

Retain the linear term of the deformation \(f_t=f_0(1+th)\) in the matrix comparison. On the underlying
\(k\)-vector space define
\[
 S_t\!\left(\sum_{a=0}^3u^a c_a(f_0)\right)
       =\sum_{a=0}^3u^a c_a(f_t).
\]
The coefficient of \(t^r\), for \(r\ge1\), raises valuation
by at least \(rj_\Sigma\): the \(r\)-th Hasse derivative of
\(c_a\) lowers its \(T\)-valuation by at most \(r\),
whereas \((f_0h)^r\) has valuation at least \(r(4+j_\Sigma)\).
The inverse of \(S_t\) has the same bound, by its convergent
geometric expansion. Since
\(M_t(z)=S_t^{-1}M_0(z)S_t\), its coefficient of \(t^r\)
for \(r\ge1\) belongs to
\(\frP^{v_E(z)+rj_\Sigma}\). All these expansions can be
evaluated at \(t=1\). In particular,
\[
 Y_z:=M_1(z)M_0(z)^{-1}-1\in\frP^{j_\Sigma}.
\]

We claim that
\begin{equation}
 \Res_F\left(
   \tr_F(M_0(\beta_0)Y_z)\,\frac{dT}{T}\right)
 =\Res_E\left(\beta_0h\,\frac{dz}{z}\right).
 \label{eq:embedding-residue-comparison}
\end{equation}
Terms of degree at least two in \(t\), after multiplication
by \(M_0(\beta_0)\), belong to
\(\frP^{2j_\Sigma-s_\Sigma}=\frP\). Their traces lie
in \(T\OO_F\), so only the first variation contributes.
First suppose \(f_0'(u)\ne0\), and let \(\dot S\) be the
coefficient of \(t\) in \(S_t\). Define the \(F\)-linear map
\(\partial_{\mathrm{bas}}(u^a)=a u^{a-1}\) on the chosen basis. Termwise
differentiation gives, as operators on \(E\),
\[
 \dot S=M_0(c)(\partial_u-\partial_{\mathrm{bas}}),\qquad c=f_0h/f_0'.
\]
The first variation of \(M_t(z)\) is
\([M_0(z),\dot S]\). In the trace after multiplication by
\(M_0(\beta_0)M_0(z)^{-1}\), the commutator with
\(M_0(c)\partial_{\mathrm{bas}}\) contributes zero, by cyclicity and commutativity
of multiplication operators. The remaining term gives, in
characteristic two,
\[
 \tr_F\bigl(
 M_0(\beta_0)[M_0(z),\dot S]M_0(z)^{-1}\bigr)
 =\Tr_{E/F}\left(\beta_0c\,\frac{z'}z\right).
\]
The trace--residue identity, with
\(dT/T=f_0'du/f_0\), proves the claim in this case.

If $f_0'=0$, take an odd $N>s_\Sigma+4$ and replace
$f_0,f_1$ by $g_0=f_0+u^N$, $g_1=g_0(1+h)$. Keep $z,h,\beta_0$
fixed. The separable residue calculation for $g_0$ uses only
$v_E(\beta_0)=-s_\Sigma$. It therefore has exactly the same
right-hand side. For $i=0,1$, the relative change from $f_i$
to $g_i$ has valuation $N-4$. By the expansion for $S_t$ above,
each multiplication matrix of $y\in E^\times$ consequently
changes by an element of $\frP^{v_E(y)+N-4}$. Thus $Y_z$ changes
by an element of $\frP^{N-4}$, and the change in the matrix
under the trace lies in $\frP^{N-4-s_\Sigma}\subset\frP$.
Its trace has zero logarithmic residue, proving
\eqref{eq:embedding-residue-comparison} also in this case.

The containment for \(Y_z\), applied also with the embeddings
reversed, gives
\[
 M_0(E^\times)(1+\frP^{j_\Sigma})
       =M_1(E^\times)(1+\frP^{j_\Sigma}).
\]
Moreover,
\(M_1(\beta_1)-M_0(\beta_0)\in\frP^{1-j_\Sigma}\).
Hence the two ordinary characters agree on
\(1+\frP^{j_\Sigma}\). On \(M_1(z)\), the first extended
type takes the value
\[
 \xi_0(z)\,
 \psi_F\bigl(\tr_F(M_0(\beta_0)Y_z)\bigr)
 =\xi_1(z),
\]
by the residue identity. The extended characters therefore
agree on the common group, and their compact inductions are
isomorphic.

A change of uniformizer only changes the representative
differential in the already treated set. A conjugation of the
tame inducing pair transports \(b\), the character, and
the differential together, and identifies the resulting
\(F\)-linear types. Lemma~\ref{lem:canonical-tame-induction}
accounts for every choice of that pair. This proves the assertion.
\end{proof}

\begin{theorem}[The odd Fourier bijection]
\label{thm:odd-fourier-bijection}
The normalized Fourier construction \eqref{eq:odd-candidate}
depends only on the isomorphism class of the supercuspidal
representation defined by the odd minimal type. It induces a
bijection between all quartic supercuspidals of odd Swan conductor
and the four-dimensional
Weil representations with irreducible inertia and odd Swan
conductor. Its inverse is the map defined in Propositions~\ref{prop:odd-fourier-inverse} and~\ref{prop:odd-inverse-independence}.
\end{theorem}
\begin{proof}
Lemma~\ref{lem:quartic-odd-type-exhaustion} gives precisely the
automorphic domain in the statement.
Suppose two odd minimal types induce the same representation.
By the conductor formula they have the same
\(s_\Sigma=2j_\Sigma-1\). Write \(j=j_\Sigma\) and let
\(\frP_i\) be the two chain radicals. A nonzero vector
transforming by \(\Lambda_1\) in the second compact induction
is nonzero at some group element. Evaluating there and conjugating
the second datum, we obtain
\(\Lambda_1=\Lambda_2\) on \(J_1\cap J_2\).
In particular the ordinary laws agree on
\(1+(\frP_1^j\cap\frP_2^j)\). For the trace pairing at
conductor ideal \(T\OO_F\), the dual of \(\frP_i^j\) is
\(\frP_i^{1-j}\), as is seen by pairing opposite matrix
entries in a chain basis. Taking the dual of the intersection
therefore gives
\[
 \beta_2-\beta_1\in\frP_1^{1-j}+\frP_2^{1-j}.
\]
Choose a common matrix \(\beta_*\in\beta_i+\frP_i^{1-j}\)
for \(i=1,2\). Then \(\beta_*\beta_i^{-1}\in1+\frP_i^j\),
since \(1-j+s_\Sigma=j\). Thus \(\beta_*\) translates
both chains by \(-s_\Sigma\).

Choose integers \(c,d\) with \(4c-s_\Sigma d=1\).
The operator \(w=T^c\beta_*^d\) translates both chains by one.
On a lattice modulo \(T\) it is nilpotent, and its determinant
has valuation one. Hence its characteristic polynomial is
Eisenstein. Each lattice of either chain is an ideal of
\(\OO_F[w]\) up to scaling, since the space is an \(F[w]\)-line
and \(w\) generates the maximal ideal of its valuation ring.
Successive multiplication by \(w\) gives all fractional ideals.
Thus the orders and radicals coincide, say with radical \(\frP\).

The uniformizers \(w_i=T^c\beta_i^d\) satisfy
\(w_iw^{-1}\in1+\frP^j\), since all these translations
normalize the radical powers. Substituting \(w_i\) for \(w\)
in an integral unit polynomial with unit constant term does
not change its class modulo \(1+\frP^j\). Such polynomials
give all units in each field, by the integral power bases.
Together with the uniformizer comparison this gives
\(J_1=J_2=F[w]^\times(1+\frP^j)\). The equality on the
intersection now identifies the full extended characters,
say with \(\Lambda\) on \(J\), and
\[
 \beta_2-\beta_1\in\frP^{1-j_\Sigma}.
\]
Put \(b_i=T\beta_i\) and \(e=4-s_\Sigma\), the signed valuation of \(b_i\) (so \(e_{\mathrm{FT}}=|e|\)). Thus \(e\)
is odd and
\(b_2b_1^{-1}\in1+\frP^{j_\Sigma}\).

Choose a uniformizer \(u_1\) of \(E_1=F[\beta_1]\) for
which \(b_1=a u_1^e\), with \(a\in k^\times\), as in
Lemma~\ref{lem:fourier-tame-extension}. There is a uniformizer
\(u_2\) of \(E_2=F[\beta_2]\) satisfying
\[
 b_2=a u_2^e,\qquad u_2u_1^{-1}\in1+\frP^{j_\Sigma}.
\]
Here the required root can be constructed in the matrix algebra.
On \(\frP^r/\frP^{r+1}\)
consider conjugation by \(u_1\). Since
\(u_1^4/T\) is a scalar modulo \(\frP\),
\(\Ad(u_1)^4=1\). The linearization of the \(e\)-th power
map, in relative coordinates, is a power of \(\Ad(u_1)\)
times the Laurent polynomial
\[
 D_e(\Ad(u_1)),\qquad D_e(X)=\frac{X^e-1}{X-1}.
\]
This operator is invertible: \((\Ad(u_1)-1)^4=0\) and
\(D_e(1)=e=1\) in \(k\). For \(e<0\), apply the preceding operator identity to \(u_1^{-1}\) and \(-e>0\). Starting with \(u_1\), correct the error successively
in \(\frP^r/\frP^{r+1}\), for \(r\ge j_\Sigma\).
The quadratic error has valuation at least \(2r\ge r+1\),
so completeness gives a root \(u_2\) with the asserted
congruence. It commutes with \(b_2=a u_2^e\). The
centralizer of \(b_2\) is the degree-four field \(E_2\),
so the root lies in that field and has valuation one.

Identify the abstract fields \(k((u_1))\) and \(k((u_2))\)
by their uniformizers, writing the common field as \(E=k((u))\).
The element \(b=a u^e\) is fixed. Let \(f_i(u)\) be the
image of the scalar \(T\) in the \(i\)-th field. The
congruence between the two uniformizers gives
\[
 f_2=f_1(1+h),\qquad h\in\pp_E^{j_\Sigma}.
\]
Indeed, substitution of \(u_2\) for \(u_1\) in the series
\(f_1\), of valuation four, changes its value by an element
of \(\frP^{4+j_\Sigma}\).

To compare matrices in exactly the bases used in
\eqref{eq:embedding-residue-comparison}, choose a vector of
lattice valuation zero. The change from its basis obtained by
successive powers of \(u_1\) to that obtained by successive
powers of \(u_2\) belongs to \(1+\frP^{j_\Sigma}\).
It therefore belongs to \(J\) and preserves the
one-dimensional character \(\Lambda\) under conjugation.
In these bases write \(M_i(z)\) for multiplication by \(z\),
and \(\xi_i(z)=\Lambda(M_i(z))\). The same residue identity
now gives, on all of \(E^\times\),
\[
 \frac{\xi_2(z)}{\xi_1(z)}
 =\Psi\Res_E\left(
       \frac{b}{f_1}h\,\frac{dz}{z}\right)
 =\AS_{\Psi,E}\!\left(\frac{b}{f_2}-\frac{b}{f_1}\right)(z).
\]
The last equality again uses \(2j_\Sigma-s_\Sigma=1\).
Consequently the arithmetic characters
\[
 \xi_1\AS_{\Psi,E}(-b/f_1)
       =\xi_2\AS_{\Psi,E}(-b/f_2)
\]
agree. Their tame inducing extensions, coordinate \(b\), and
normalizing constants also agree. The two normalized Fourier
parameters are therefore isomorphic. This proves independence
of the minimal type data.

Proposition~\ref{prop:odd-fourier-inverse} gives every odd
parameter, and Proposition~\ref{prop:odd-inverse-independence}
makes its associated supercuspidal representation well-defined.
Starting from a minimal type, one may take
\(\Omega_{\mathrm{FT}}=db/T\) in the inverse: the ordinary
type identity and integration by parts give
\eqref{eq:odd-inverse-differential}. This choice recovers the
original embedding, parameter, and field character.
Thus the forward construction and the assignment of Proposition~\ref{prop:odd-fourier-inverse} are mutually inverse.
\end{proof}

\subsubsection{Unramified twists and contragredients}

\begin{proposition}[Unramified twists and contragredients]
\label{prop:odd-fourier-covariance}
The odd Fourier construction commutes with unramified twists and contragredients. It is also unchanged by replacing the residue additive character \(\Psi\) by \(\Psi(a\,\cdot)\) for \(a \in k^\times\) and simultaneously replacing \(\beta\) by \(a^{-1}\beta\).
\end{proposition}
\begin{proof}
For an unramified character \(\mu\) of \(F^\times\) with value \(\alpha\) on \(T\), its pullback by the field norm to \(E\) is the unramified character with value \(\alpha\) on a uniformizer of \(E\), since both relevant extensions are totally ramified. Tame induction and the Fourier functor commute with this unramified twist, including its Frobenius scalar. On the type, it is precisely twisting by \(\mu \circ \det\).

For the dual type, use \(\xi_{\mathrm{odd}}^{-1}\) and \(-\beta=\beta\). Its inducing character is \(\xi_{\mathrm{FT}}^{-1}\). Laumon's Fourier-duality identity \cite[Theorem~2.4.3]{Laumon} introduces the Tate twist \(\mathbb Q_{\ell_0}(1)\). The square of the prescribed normalization scalar is \(q^{-1}\). Consequently the Tate twist exactly converts the inverse normalization scalar into the original one, proving compatibility with contragredients.

For the change of residue additive character, put \(b'=a^{-1}b\). Both the Artin--Schreier character \(\AS_{\Psi(a\,\cdot)}(-a^{-1}\beta)\) and the bilinear kernel \(\AS_{\Psi(a\,\cdot)}(b'/T)\) are unchanged.
\end{proof}

\subsection{The standard factor and determinant of the odd Fourier family}\label{rev-odd-standard}

\begin{lemma}[Odd-degree tame induction constants]
\label{lem:odd-tame-constant}
Let \(E/B\) be totally tamely ramified of odd degree \(e_{\mathrm{tame}}\), with common residue field \(k\), and let \(z\) be a uniformizer of \(B\). For the additive character defined by \(dz\),

\[
 \lambda_{E/B}(\psi_{B,dz})=1.
\]

The permutation determinant \(\Delta_{E/B}=\det \Ind_{W_E}^{W_B}1\) is unramified and satisfies

\begin{equation}
\Delta_{E/B}(z)=(-1)^{f(e_{\mathrm{tame}}^2-1)/8}.
 \label{eq:odd-tame-permutation}
\end{equation}
\end{lemma}
\begin{proof}
On inertia the permutation representation is the regular representation of a cyclic group of odd order \(e_{\mathrm{tame}}\), so its determinant is trivial. On the roots of a tame uniformizer equation, any Frobenius lift acts as an affine permutation \(i\longmapsto qi+a\) of \(\mathbb Z/e_{\mathrm{tame}}\mathbb Z\). Translation has odd order and therefore sign one. Multiplication by two permutes the pairs \(\{j,-j\}\); its sign is the number of reversals of these pairs. That number is

\[
 (e_{\mathrm{tame}}-1)/2-\lfloor e_{\mathrm{tame}}/4\rfloor
       \equiv(e_{\mathrm{tame}}^2-1)/8\pmod2.
\]

Raising to the \(f\)-th power proves \eqref{eq:odd-tame-permutation}.

For the induction constant, decompose the permutation representation into Frobenius orbits of tame characters. Dual, non-self-dual orbits contribute a product of root numbers equal to their determinant at \(-1\), hence one. A nontrivial self-dual orbit has even length \(2h_{\mathrm{orb}}\). Its character over the unramified extension of degree \(2h_{\mathrm{orb}}\) is trivial on \(\mathbb F_{q^{h_{\mathrm{orb}}}}^\times\); its uniformizer value is one. To verify that the uniformizer value is one without choosing a Frobenius extension, use the affine action $x\mapsto ax^q$ displayed above. The product of its scalar coefficients along the orbit is one because its two halves have opposite exponents.

Put \(q_0=q^{h_{\mathrm{orb}}}\). The corresponding finite Gauss sum over \(\mathbb F_{q_0^2}\) is \(q_0\). Indeed, partition its nonzero elements into lines over \(\mathbb F_{q_0}\). The unique trace-zero line is \(\mathbb F_{q_0}\), and contributes \(q_0-1\). Every other line has additive sum \(-1\); the sum of the multiplicative-character values on those lines is \(-1\), because the character is a nontrivial character of \(\mathbb F_{q_0^2}^\times/\mathbb F_{q_0}^\times\). The total is therefore \((q_0-1)-(-1)=q_0\). Dividing by \(q_0\) gives root number one. Unramified induction has constant one for the conductor-zero character defined by \(dz\). The trivial constituent also has root number one. Multiplying the contributions proves the assertion.
\end{proof}

\begin{lemma}[The odd-Swan rank-one integral]
\label{lem:odd-rank-one-integral}
Let \(E=k((u))\), let \(\omega\ne0\) be a differential with \(n_\omega=v_E(\omega)\), and let \(\vartheta\) be a quasi-character of \(E^\times\) of odd Swan conductor \(s_\Sigma\). Put \(j_\Sigma=(s_\Sigma+1)/2\). Suppose

\[
 \vartheta(1+x)=\Psi\Res_E(c x\omega),
 \qquad x\in\pp_E^{j_\Sigma},
 \qquad v_E(c)=-s_\Sigma-1-n_\omega.
\]

Then, with self-dual measure for \(\psi_{E,\omega}(y)=\Psi\Res_E(y\omega)\),
\[
 \eps_E(1/2,\vartheta,\psi_{E,\omega})
       =\vartheta(c)^{-1}\Psi\Res_E(c\omega).
\]
\end{lemma}
\begin{proof}
Give \(\OO_E\) additive volume one and use the rank-one Gauss integral over \(v_E(y)=-s_\Sigma-1-n_\omega\). Average this integral under multiplication of its variable \(y\) by \(1+x\), for \(x\) in \(\pp_E^{j_\Sigma}/\pp_E^{s_\Sigma+1}\). The averaging character is

\[
 x\longmapsto\Psi\Res_E((y-c)x\omega).
\]

The perfect residue pairing makes its average zero unless \(y/c\) belongs to \(U_E^{j_\Sigma}\). On that coset the multiplicative character and additive character cancel exactly. Its additive measure is

\[
 |c|_E\vol(\pp_E^{j_\Sigma})
 =q^{s_\Sigma+1+n_\omega-j_\Sigma}
 =q^{j_\Sigma+n_\omega}.
\]

The Langlands central normalization divides this integral by \(q^{j_\Sigma+n_\omega}\). This proves the formula, retaining the complete value \(\vartheta(c)\).
\end{proof}

\begin{lemma}[Scalar factors of minimal types]
\label{lem:odd-scalar-gj}
Let the minimal type be as in Definition~\ref{def:odd-Fourier-data}, and let \(\chi\) be any quasi-character of \(F^\times\), of Swan conductor \(m\). For \(m>0\), choose an ordinary coefficient \(C\) of valuation \(-m\), so

\[
 \chi(1+y)=\psi_F(Cy),\qquad
 y\in T^{\lfloor m/2\rfloor+1}\OO_F.
\]

For a tame character set \(m=0\), \(C=0\). Put \(\beta_C=\beta+C\) and \(P_C=N_{E/F}(\beta_C)\). Then

\begin{equation}
\eps_F(s,\pi\otimes(\chi\circ\det),\psi_F)
  =\xi_{\mathrm{odd}}(\beta_C)^{-1}\chi(P_C)^{-1}
       \psi_F(\Tr_{E/F}\beta)
          q^{s_\Sigma(1/2-s)}
       \quad(4m<s_\Sigma),
 \label{eq:odd-low-scalar}
\end{equation}

whereas

\begin{equation}
\eps_F(s,\pi\otimes(\chi\circ\det),\psi_F)
  =\xi_{\mathrm{odd}}(\beta_C)^{-1}
       \psi_F(\Tr_{E/F}\beta)
       \chi(P_C/C^4)^{-1}
         \eps_F(s,\chi,\psi_F)^4
       \quad(4m>s_\Sigma).
 \label{eq:odd-high-scalar}
\end{equation}

\end{lemma}
\begin{proof}
We use the hereditary order of Definition~\ref{def:odd-Fourier-data}. For the self-dual trace measure,
\[
 (\frP^j)^\perp=\frP^{1-j},\qquad
 \vol(\frP^j)=q^{2-4j}.
\]
Indeed, an Iwahori order has index \(q^6\) in a maximal order of volume \(q^8\), and each radical step has index \(q^4\). Put \(S_\chi=\max(s_\Sigma,4m)\) and \(j_\chi=\lfloor S_\chi/2\rfloor+1\). For an element \(X\) of \(\frP^{j_\chi}\), its degree-\(i\) elementary coefficient has valuation at least \(\lceil i j_\chi/4\rceil\): this follows either from the lattice-chain weights in each principal minor, or by applying the characteristic polynomial to the lattice-preserving operator \(T^{-j_\chi}X^4\). Thus the trace lies in the ordinary range of \(\chi\), and all determinant terms of degree at least two are killed by \(\chi\). Consequently

\[
 \chi(\det(1+X))=\psi_F(C\tr_F X).
\]

Choose a type matrix coefficient with value one at the identity. In the Godement--Jacquet functional equation \cite{GJ}, use the function
\[
 \Phi(1+X)=\psi_F(-\tr_F(\beta_C X)),
 \qquad X\in\frP^{j_\chi},
\]
and zero elsewhere. Its Fourier transform is
\[
 \widehat\Phi(Y)=\vol(\frP^{j_\chi})
       \psi_F(\tr_F Y)
        1_{\beta_C+\frP^{1-j_\chi}}(Y).
\]
The original integral is a nonzero group volume, and this volume occurs in the dual integral as well. Its Fourier support is \(\beta_C+\frP^{1-j_\chi}\), its constant character factor is

\[
 \xi_{\mathrm{odd}}(\beta_C)^{-1}\chi(P_C)^{-1}
       \psi_F(\Tr_{E/F}\beta),
\]

and \(\Tr(4C)=0\) in characteristic two. If \(S_\chi=s_\Sigma\), the support is \(\beta_C(1+\frP^{j_\chi})\), all ordinary characters cancel, and the formula \(\vol(\frP^{j_\chi})=q^{2-4j_\chi}\) established at the start of this proof gives \eqref{eq:odd-low-scalar}.

If \(S_\chi=4m\), the Fourier support is \(\beta_C(1+\frP^{2m})\), where the original type is ordinary because \(2m\ge j_\Sigma\). Its \(\beta\) character cancels. The remaining middle quotient is \(\frP^{2m}/\frP^{2m+1}\), of dimension four over \(k\). The volume and determinant exponent contribute

\[
 q^{4m(1/2-s)-2}.
\]

For \(m=2a\), choose the four diagonal coordinates of \(T^a \mathfrak A\) as representatives. The normalized finite sum is the fourth power of the rank-one middle sum

\[
 G_\chi=q^{-1/2}\sum_{u\in k}
   \psi_F(CT^a\widetilde u)\chi(1+T^a\widetilde u)^{-1}.
\]

The rank-one Gauss integral is

\[
 \eps_F(s,\chi,\psi_F)
   =\chi(C)^{-1}\psi_F(C)q^{m(1/2-s)}G_\chi.
\]

For \(m=2a+1\), choose a lattice shift \(\varpi_{\mathfrak A}\) with \(\varpi_{\mathfrak A}^4=TI_4\). Representatives are \(X=T^a \varpi_{\mathfrak A}^2 \diag(u_0,u_1,u_2,u_3)\). Their trace is zero, and

\[
 \det(1+X)=(1+T^{m} u_0u_2)(1+T^{m} u_1u_3).
\]

Writing \(\bar c_\chi\) for the nonzero residue of \(CT^{m}\), the normalized finite sum is exactly

\[
 q^{-2}\sum_{u_0,u_1,u_2,u_3\in k}
       \Psi(\bar c_\chi(u_0u_2+u_1u_3))=1.
\]

This is the fourth power of the rank-one value for the even Artin conductor \(m+1\), which has no middle sum. Restoring the constant character factor, and using \(\psi_F(C)^4=1\), gives \eqref{eq:odd-high-scalar} in both parities.
\end{proof}

\subsubsection{Arithmetic normalization of the Fourier transform}

\begin{lemma}[The determinant of the Fourier transform at infinity]
\label{rem:fourier-infinity-determinant}
Let \(R\) be a Weil representation of \(k((z))\) whose slopes exceed
one, and put \(r=\dim R\) and
\(W=\mathcal F^{(\infty,\infty)}R\). Write \(\eps_0\) for the
zero-extension local constant and
\(\mathfrak d_t(V)=(-1)^{\dim V}\det V(t)\). Then
\[
 \mathfrak d_T(W)=q^{-r}\det R(-1)\,
                  \mathfrak d_z(R)^{-2}\eps_0(R,dz).
\]
\end{lemma}
\begin{proof}
Put \(s=\Sw R\). By exactness one may work on simple
constituents. As in Corollary~\ref{cor:loc-small}, remove
an unramified twist to make the image finite. A constant twist
of value \(c\) multiplies the left hand side by \(c^{s-r}\)
and the right hand side by \(c^{-2r}c^{r+s}\).
By \cite[Theorem~2.2.2.2]{Laumon} realize \(R\) at infinity
on \(\mathbf G_m\), with tame opposite germ. Write $z=1/x$,
let $U$ be its germ at $x=0$, and put $u=\Sw U=0$ and
$A_0=\eps_0(U,dx)$. The Fourier transform of its extension by zero
is lisse on the finite dual line up to the Fourier shift, since all
slopes of $R$ exceed one. Let $D$ be the determinant of its unshifted
stalk at zero, evaluated on geometric Frobenius. Proper base change
identifies this stalk with the degree-one compact cohomology of the
original sheaf on $\mathbf G_m$. Its dimension is $s+u$ by the
Grothendieck--Ogg--Shafarevich formula. Lemma~\ref{lem:loc-line}
on $\mathbf P^1$ for $dx$ therefore gives
\[
 (-1)^{s+u}D=q^r A_0\,\eps_0(R,-z^{-2}dz).
\]

At dual infinity stationary phase gives the sum of
$\mathcal F^{(0,\infty)}U$ and $W=\mathcal F^{(\infty,\infty)}R$.
Their signed determinants are $A_0$ and $\mathfrak d_T(W)$,
respectively, and their ranks add to $(r+u)+(s-r)=s+u$.
The two-ended determinant identity in \S\ref{loc:punctures} applied to the dual affine coordinate identifies the
determinant at its reciprocal uniformizer with $D$. Hence
$(-1)^{s+u}D=A_0\mathfrak d_T(W)$. Cancellation and the
change of differential \eqref{eq:loc-rules} give
\[
 \mathfrak d_T(W)=q^r\eps_0(R,-z^{-2}dz)
       =q^{r-2r}\det R(-1)\,\mathfrak d_z(R)^{-2}\eps_0(R,dz).
\]
In characteristic two write \(d=\mathfrak d_z(R)\),
\(d'=\mathfrak d_T(W)\), \(A=\eps_0(R,dz)\).
The slopes of \(W\) exceed one and its rank is \(s-r\).
Applying the identity just proved to \(W\), geometric inversion
gives
\[
 q^r d=q^{-(s-r)}(d')^{-2}\eps_0(W,dT),\qquad
 \eps_0(W,dT)=q^{s-2r}d^{-3}A^2 .
\]
In particular the first determinant contains \(q^{-r}\).
\end{proof}

\begin{proposition}[The arithmetic normalization]
\label{prop:odd-arithmetic-basic}
Let \(\pi\) and \(\Sigma\) be obtained from the fixed data of Definition~\ref{def:odd-Fourier-data} and Proposition~\ref{prop:odd-fourier-construction}. Then
\[
 \det\Sigma(T)=\xi_{\mathrm{odd}}(T),\qquad
 \eps_F(1/2,\Sigma,\psi_F)
   =\xi_{\mathrm{odd}}(\beta)^{-1}
            \psi_F(\Tr_{E/F}\beta).
\]
\end{proposition}
\begin{proof}
In this proof write \(\eps_0(U,dz)\) for Laumon's modified local constant. For a representation with no inertia invariants,
\[
 \eps_0(U,dz)=q^{(\dim U+\Sw U)/2}
                    \eps(1/2,U,\psi_{dz}).
\]
Indeed $j_!U$ and $j_*U$ then have the same zero stalk.
Laumon's rank-one normalization is Tate's with differential $dz$,
and induction in virtual rank zero determines the higher-rank
constant \cite[(3.1.5.4)(iv)--(v)]{Laumon}. The character of $dz$
has conductor zero. Twisting by the half power of the norm to pass
from spectral parameter $0$ to $1/2$ multiplies the constant
by $q^{-(\dim U+\Sw U)/2}$, by \cite[(3.1.5.1)--(3.1.5.2) and
(3.1.5.6)]{Laumon}. Write \(\vartheta=\xi_{\mathrm{FT}}\). Relation \eqref{eq:odd-type-ordinary}, the Artin--Schreier reciprocity formula, and the same linearization used in Proposition~\ref{prop:odd-fourier-inverse} give

\[
 \vartheta(1+x)=\Psi\Res_E(x\,db/T),
 \qquad x\in\pp_E^{j_\Sigma}.
\]

For \(s_\Sigma<4\), use \(z=b\), so \(e_{\mathrm{FT}}=4-s_\Sigma\) and \(n_\omega=3-s_\Sigma\). The coefficient in Lemma~\ref{lem:odd-rank-one-integral} is \(c=T^{-1}\). Lemma~\ref{lem:odd-rank-one-integral} and the tame induction constant of Lemma~\ref{lem:odd-tame-constant} give

\begin{equation}
A_\eps:=\eps_0(R,db)=q^2\xi_{\mathrm{odd}}(T).
 \label{eq:odd-fourier-epsilon-zero}
\end{equation}

Here the two Artin--Schreier factors cancel because

\[
 \Res_E(db/T)
   =\Res_E(\beta\,dT/T),
\]

as \(db/T=d \beta+\beta dT/T\) and an exact differential has zero residue.

For \(s_\Sigma>4\), use \(z=b^{-1}\), so \(e_{\mathrm{FT}}=s_\Sigma-4\) and \(n_\omega=s_\Sigma-5\). In characteristic two the coefficient is \(c=b^2/T\). Lemmas~\ref{lem:odd-rank-one-integral} and~\ref{lem:odd-tame-constant} give

\begin{equation}
A_\eps:=\eps_0(R,d(b^{-1}))
  =q^{s_\Sigma-2}\vartheta(b)^{-2}\xi_{\mathrm{odd}}(T).
 \label{eq:odd-fourier-epsilon-infinity}
\end{equation}

To apply the precise arithmetic Fourier identities, set

\[
 \mathfrak d_z(R)=(-1)^{e_{\mathrm{FT}}}\det R(z),\qquad
 W=\mathcal F_{s_\Sigma}(R).
\]

Since \(-1=1\) in the field, the determinant sign character at \(-1\) is one. The identities needed are

\begin{equation}
\begin{array}{lll}
 s_\Sigma<4:
 &\det W(T)=A_\eps,
 &\eps_0(W,dT)
      =q^{s_\Sigma}\mathfrak d_b(R)^{-1}A_\eps^2,\\[2mm]
 s_\Sigma>4:
 &\det W(T)=q^{-e_{\mathrm{FT}}}\mathfrak d_{b^{-1}}(R)^{-2}A_\eps,
 &\eps_0(W,dT)
      =q^{s_\Sigma-2e_{\mathrm{FT}}}\mathfrak d_{b^{-1}}(R)^{-3}A_\eps^2.
 \end{array}
 \label{eq:odd-fourier-arithmetic-identities}
\end{equation}
For the first row \(W=\mathcal F^{(0,\infty)}R\)
has rank \(e_{\mathrm{FT}}+s_\Sigma\). Equation \eqref{eq:loc-rules}
gives its signed determinant \(A_\eps\). We apply Corollary~\ref{cor:loc-small}
to \(W\). The inverse transform has signed determinant
\(q^{e_{\mathrm{FT}}}\mathfrak d_b(R)\), giving precisely the
first row. For the second row use the calculation just given.
Lemma~\ref{rem:fourier-infinity-determinant} verifies the power of
$q$ in the second determinant.
The determinant induction formula is
\[
 \det R(z)=\Delta_{E/B}(z)\vartheta(z),
 \qquad \Delta_{E/B}^2=1.
\]

Equations~\eqref{eq:odd-fourier-epsilon-zero}--\eqref{eq:odd-fourier-arithmetic-identities}, together with \(\mathfrak c_{s_\Sigma}^4=q^{-2}\), immediately give \(\det \Sigma(T)=\xi_{\mathrm{odd}}(T)\) in both cases. In the second case the factors \(\vartheta(b)^2\) and \(\vartheta(b)^{-2}\) cancel exactly.

Calculate the central epsilon constant as well. The Weil parameter has no inertia invariants, rank four, and Swan conductor \(s_\Sigma\); thus

\[
 \eps_F(1/2,\Sigma,\psi_{F,dT})
   =q^{-(s_\Sigma+4)/2}\eps_0(\Sigma,dT).
\]

Unramified twisting multiplies the modified constant by
\(\mathfrak c_{s_\Sigma}^{s_\Sigma+4}\). For the finite-zero case substitute \eqref{eq:odd-fourier-epsilon-zero} into the first epsilon identity of \eqref{eq:odd-fourier-arithmetic-identities}; for the infinity case substitute \eqref{eq:odd-fourier-epsilon-infinity} into the second.  Changing the additive differential from \(dT\) to \(dT/T\) then gives in both cases

\[
 \eps_F(1/2,\Sigma,\psi_F)
  =(-1)^{f((s_\Sigma+4)^2-1)/8}
       \Delta_{E/B}(z)\,
       \frac{\xi_{\mathrm{odd}}(T)}{\vartheta(b)}.
\]

By \eqref{eq:odd-tame-permutation}, the first two factors have product one: the difference between \((s_\Sigma+4)^2\) and \(e_{\mathrm{FT}}^2\) is \(16s_\Sigma\), whose quotient by eight is even. Finally,

\[
 \frac{\xi_{\mathrm{odd}}(T)}{\vartheta(b)}
 =\xi_{\mathrm{odd}}(\beta)^{-1}
     \AS_{\Psi,E}(\beta)(b)
 =\xi_{\mathrm{odd}}(\beta)^{-1}
     \Psi\Res_E(\beta\,dT/T).
\]

The last equality uses \(\beta db/b=\beta dT/T+d \beta\). This proves the epsilon-factor identity.
\end{proof}

\subsubsection{The determinant and the untwisted comparison}

\begin{proposition}[The determinant]
\label{prop:odd-full-determinant}
For every odd \(s_\Sigma\) and every \(z\) in \(F^\times\),

\[
 \det\Sigma(z)=\xi_{\mathrm{odd}}(z)=\omega_\pi(z).
\]
\end{proposition}
\begin{proof}
First let \(a\) belong to \(k^\times\). Replace the target coordinate by \(T'=aT\) and the original coordinate by \(b'=ab\). The bilinear Fourier kernel is unchanged. Proposition~\ref{prop:odd-arithmetic-basic}, in these coordinates, gives \(\det \Sigma(aT)=\xi_{\mathrm{odd}}(aT)\). Dividing by its equality at \(T\) proves the assertion on \(k^\times\).

For principal units, let \(A\) belong to \(k\) and use the exact substitution

\[
 T'=\frac{T}{1+AT},\qquad
 \beta'=\beta(1+AT),\qquad
 b=T'\beta',\qquad
 \vartheta'=\vartheta\AS_{\Psi,E}(Ab),
 \quad\vartheta=\xi_{\mathrm{FT}}.
\]

Here the field \(E\) is unchanged. The two exact identities

\[
 \beta'\,dT'/T'=\beta\,dT/T,
 \qquad
 \vartheta'\AS_{\Psi,E}(\beta')
      =\xi_{\mathrm{odd}}
\]

show that these are minimal type data with the same field quasi-character, for the additive character defined by \(dT'/T'\). The Fourier kernels also satisfy the exact identity

\[
 \vartheta'\AS_{\Psi}(b/T')
      =\vartheta\AS_{\Psi}(b/T).
\]

Induction and projection of the Artin--Schreier factor therefore identify the resulting arithmetic Fourier representation with the original \(\Sigma\), viewed in the coordinate \(T'\). Proposition~\ref{prop:odd-arithmetic-basic} at that uniformizer gives

\[
 \det\Sigma\bigl(T/(1+AT)\bigr)
      =\xi_{\mathrm{odd}}\bigl(T/(1+AT)\bigr).
\]

Together with its equality at \(T\), this proves the equality on \(1+AT\).

It remains to justify passage from these linear units to all principal units. Let \(k'/k\) be any finite extension of degree \(d_{\mathrm{res}}\), and extend the additive character by trace. Put \(F'=k'((T))\), \(E'=k'((u))\), and \(\xi'_{\mathrm{odd}}=\xi_{\mathrm{odd}} \circ N_{E'/E}\). Relation \eqref{eq:odd-type-ordinary} is preserved: on its high-unit group all quadratic terms in the norm have depth at least \(2j_\Sigma=s_\Sigma+1\) and are killed by the field quasi-character. Tame induction and the arithmetic Fourier functors commute with this constant extension. The normalization scalars obey

\[
 \frac{\mathfrak c_{s_\Sigma}(k')}
      {\mathfrak c_{s_\Sigma}(k)^{d_{\mathrm{res}}}}=(-1)^{d_{\mathrm{res}}+1}.
\]

Their discrepancy is an unramified sign, whose fourth power is one. Thus the determinant of the candidate over \(F'\) equals the determinant of the restriction of the original candidate, even for even-degree constant extensions. Applying the preceding linear-unit calculation over \(k'\) and using local reciprocity gives equality on

\[
 N_{F'/F}(1+AT),\qquad A\in k'.
\]

The norm of an element of \(F'\) computed in \(E'/E\) is the same product of coefficient-field conjugates, so the field-character side is exactly \(\xi_{\mathrm{odd}}\) evaluated on this norm.

Every polynomial in \(1+Tk[T]\) is a product of such norms: factor it into linear factors over a finite extension and group the factors into Frobenius orbits. These polynomials are dense in \(U_F^1\). Both characters are smooth on the unit group, so they agree on all of \(U_F^1\). Their values on \(T\), \(k^\times\), and \(U_F^1\) determine the quasi-character.
\end{proof}

\begin{theorem}[The untwisted odd-Swan comparison]
\label{thm:odd-standard-comparison}
For every minimal type of Definition~\ref{def:odd-Fourier-data}, its prescribed normalized Fourier parameter satisfies

\[
 L(s,\pi)=L(s,\Sigma)=1,
 \qquad
 \eps_F(s,\pi,\psi_F)
     =\eps_F(s,\Sigma,\psi_F)
     \quad(s\in\C).
\]

The same comparison holds for every nontrivial additive character of \(F\) and after any unramified character twist.
\end{theorem}
\begin{proof}
Proposition~\ref{prop:odd-fourier-construction} gives the Weil conductor and vanishing of inertia invariants. The spectral dependence of its local constant for the conductor-one additive character \(\psi_F\) is \(q^{s_\Sigma(1/2-s)}\). Proposition~\ref{prop:odd-arithmetic-basic} and Lemma~\ref{lem:odd-scalar-gj} with \(\chi=1\) therefore give the equality for all spectral parameters. Proposition~\ref{prop:odd-fourier-covariance} gives the unramified twists. Proposition~\ref{prop:odd-full-determinant} supplies the determinant/central-character equality, so additive-character covariance gives every nontrivial additive character.
\end{proof}

\begin{corollary}[Unramified self-twists of odd types]
\label{cor:odd-no-unramified-self-twist}
The supercuspidal representation of Definition~\ref{def:odd-Fourier-data} has no nontrivial unramified self-twist.
\end{corollary}
\begin{proof}
Let an unramified quasi-character have value \(\alpha\) on \(T\). An isomorphism with the corresponding twist forces \(\alpha^4=1\) by central characters. Formula \eqref{eq:odd-low-scalar}, or its type calculation with the full field norm, makes its epsilon factor change by \(\alpha^{s_\Sigma}\), so also \(\alpha^{s_\Sigma}=1\). Since \(s_\Sigma\) is odd, these conditions force \(\alpha=1\).
\end{proof}

\subsection{Character twists of the normalized Fourier parameter}

\begin{proposition}[Swan-one Artin--Schreier twists]
\label{prop:odd-swan-one-covariance}
Assume \(s_\Sigma\ge 5\), and let

\[
 \nu_a=\AS_{\Psi,F}(a/T),\qquad a\in k.
\]

The Fourier parameter attached to \(\pi\otimes(\nu_a\circ\det)\)
is \(\Sigma\otimes\nu_a\). Consequently the rank-one local-factor comparison holds for these twists, their unramified multiples, every spectral parameter, and every nontrivial additive character.
\end{proposition}
\begin{proof}
Put

\[
 \beta'=\beta+a/T,\qquad
 \xi'_{\mathrm{odd}}
    =\xi_{\mathrm{odd}}(\nu_a\circ N_{E/F}),\qquad
 b'=T\beta'=b+a.
\]

The valuation of \(\beta'\) is still \(-s_\Sigma\), so the parameter field and lattice chain are unchanged. On \(1+\frP^{j_\Sigma}\), the determinant terms of degree at least two have valuation at least \(\lceil2j_\Sigma/4\rceil\ge2\). Indeed an element of \(\frP^{j_\Sigma}\) has all eigenvalues of valuation at least \(j_\Sigma/4\); its elementary symmetric coefficients have the corresponding integral lower bounds. Since \(\nu_a\) is trivial on \(U_F^2\), its determinant character on this group is the ordinary trace character with coefficient \(a/T\). The extended type with the displayed primed data is therefore exactly the original extended type tensored by \(\nu_a \circ \det\), on its whole domain.

Functoriality of Artin--Schreier characters and local reciprocity gives

\[
 \nu_a\circ N_{E/F}
      =\AS_{\Psi,E}(a/T),
\]

including for inseparable \(E/F\), where pullback is interpreted through the equivalence of étale sites. Hence

\[
 \xi'_{\mathrm{odd}}\AS_{\Psi,E}(-\beta')
      =\xi_{\mathrm{FT}}.
\]

Since \(s_\Sigma>4\), adding a constant to the pole coordinate leaves the complete local field unchanged: \(k(((b+a)^{-1}))=k((b^{-1}))\). The Fourier integrand changes only by the constant-in-the-original-variable factor

\[
 \AS_\Psi((b+a)/T)
       =\AS_\Psi(b/T)\nu_a.
\]

This proves the exact arithmetic parameter identity. We apply Theorem~\ref{thm:odd-standard-comparison} to the primed type and Proposition~\ref{prop:odd-fourier-covariance} to its unramified multiples.
\end{proof}

\begin{theorem}[Scalar comparison above twice the break]
\label{thm:odd-high-scalar-comparison}
For every quasi-character \(\chi\) with

\[
 m=\Sw_F(\chi)>s_\Sigma/2,
\]

the parameter of Proposition~\ref{prop:odd-arithmetic-basic} satisfies the local-factor comparison with \(\pi\) after twisting by \(\chi\), for every spectral parameter and every nontrivial additive character. In the fixed character convention, for a coefficient \(C\) as in Lemma~\ref{lem:odd-scalar-gj}, both central factors are

\[
 \omega_\pi(C)^{-1}\eps_F(1/2,\chi,\psi_F)^4.
\]
\end{theorem}
\begin{proof}
In \eqref{eq:odd-high-scalar}, the valuation of \(\beta/C\) in \(E\) is \(4m-s_\Sigma>s_\Sigma\). Lemma~\ref{lem:odd-inducing-conductor} therefore gives

\[
 \xi_{\mathrm{odd}}(\beta+C)=\xi_{\mathrm{odd}}(C)=\omega_\pi(C).
\]

Every degree-at-least-two term in \(N_{E/F}(1+\beta/C)\) has valuation strictly greater than \(m\). Its trace term has valuation strictly greater than \(m/2\). Hence the ordinary coefficient of \(\chi\) gives

\[
 \chi\!\left(N_{E/F}(1+\beta/C)\right)
       =\psi_F(\Tr_{E/F}\beta).
\]

Thus \eqref{eq:odd-high-scalar} reduces to the asserted expression.

For the Weil representation, apply \cite[Theorem~4.6 and Lemma~4.7]{DeligneHenniart}, to the dimension-zero virtual representation \(\Sigma-4\) and the rank-one representation \(\chi\). The largest break of \(\Sigma-4\) is \(s_\Sigma/4\), which is strictly smaller than \(m/2\). Their element is \(C^{-1}\), giving

\[
 \eps_F(1/2,\Sigma\otimes\chi,\psi_F)
   =\det\Sigma(C)^{-1}\eps_F(1/2,\chi,\psi_F)^4.
\]

Proposition~\ref{prop:odd-full-determinant} identifies this determinant with \(\omega_\pi\). The spectral powers agree by the conductors, and the determinant identity gives arbitrary additive characters. Both Euler factors are one.
\end{proof}

\subsubsection{Tame twists and variation of local constants}

\begin{lemma}[Detecting an unramified discrepancy at odd Swan conductor]
\label{lem:tame-fourier-arithmetic}
Let $U_1,U_2$ be rank-four Weil representations with isomorphic
irreducible inertia restrictions, equal determinants, and common
odd Swan conductor $s$. If the quotient of their central epsilon
factors for $dT/T$ has finite odd order, then $U_1\simeq U_2$.
\end{lemma}
\begin{proof}
An inertia intertwiner is unique up to scalar. Applying Frobenius
to it gives $U_2\simeq U_1\otimes\unr_F(\alpha)$ for some
$\alpha\in\C^\times$. Equality of determinants gives $\alpha^4=1$.
For $dT/T$ the exponent of an unramified twist is
$(4+s)-4=s$, so the epsilon quotient is $\alpha^s$.
As $s$ is odd, $\alpha^s$ and $\alpha$ have the same order.
This order divides four and is odd, so $\alpha=1$.
\end{proof}

\noindent\emph{Arithmetic Fourier comparison below the quartic break.}
Write \(s=s_\Sigma,\ e=|s-4|,\ \theta=\xi_{\mathrm{FT}}\) for
the data of Definition~\ref{def:odd-Fourier-data}. Take a scalar
character \(\chi\) of Swan \(m\) with \(4m<s\), and let \(C\)
be its ordinary Laurent coefficient for \(dT/T\), zero if
\(m=0\). Put
\[
 b'=b+TC,\qquad
 \theta'=\theta\,(\chi\circ N_{E/F})\,\AS_\Psi(-C).
\]
Let \(R'\) be induced from \(\theta'\) along the \(b'\)-map,
using the same Fourier end as for \(R\). We claim
\begin{equation}
 \mathcal F_s(R')\simeq\mathcal F_s(R)\otimes\chi
       \qquad\text{as Weil representations}.
 \label{eq:tame-pullback}
\end{equation}
The last two characters have Swan at most \(4m<s\). For the norm, if \(y\in\pp_E^{4m+1}\), every nonconstant term of \(N_{E/F}(1+y)-1\) has \(F\)-valuation greater than \(m\); hence \((\chi\circ N_{E/F})(1+y)=1\).
These assertions apply to inseparable \(E/F\) as well.

We apply the finite-unit linearization in the proof of
Lemma~\ref{lem:quadratic-fourier-normalization}. For a character
of Swan \(d\), write
\(c(z)=\sum_{\lfloor d/2\rfloor<i\le d}c_i z^{-i}\).
If \(v(z_0)=l>0\) and \(v(y)>ld/2\), the substitution
\(z_0^{-1}\mapsto z_0^{-1}(1+y)\), after division by
the central value and \(\AS_\Psi(c(z_0)y)\),
extends lisse with trivial special fibre. The correction bound
\(2v(y)-li>0\) for \(i\le d\) proves this also for polynomial
coefficients on the localized affine chart; every inverted
denominator specializes to a unit, and tame variation is trivial.
For \(\theta\) the ordinary
differential is \(\beta\,db/b\). In fact \eqref{eq:odd-type-ordinary} gives \(\beta\,dT/T\)
from \(\xi_{\rm odd}\), while integration by parts for
\(\AS_\Psi(-\beta)\) gives \(d\beta\) on \(U_E^j\).
Their sum is \(\beta\,db/b\) because \(b=T\beta\).

On the stationary chart for the two Fourier kernels put
\(b(u)=\lambda u^{4-s}\), \(v_u(T(u))=4\), and
\(b'(t)=b(t)+T(t)C(T(t))\) on a second copy of \(E\).
The leading term of \(b\) is unchanged, so this second map also
has tame degree \(e\). Realize \(\theta\) on the \(u\)-torus by the
finite-unit sheaf in \(1/u\), with its tame Kummer factor and
unramified constant. It is tame at \(u=\infty\). Push forward by
the monomial \(b(u)\) and extend by zero at \(b=0\). Realize \(\chi\) on the \(X\)-torus by its finite-unit sheaf in the local parameter \(1/X\), including its tame Kummer factor and unramified constant. With the two Fourier shifts, the generic stalk is the degree-two compactly supported
cohomology of
\begin{equation*}
       \Theta(u)\mathcal X(X)\AS_\Psi((b(u)-b'(t))X).
\end{equation*}
Use extension by zero at the missing torus points. As explained
after Lemma~\ref{rev-odd-chart}, a punctual contribution at \(X=0\)
has constant inverse transform and is irrelevant on positive slopes. At \(u=t,\ X=x_0=1/T(t)\) the
line is exactly \(\theta'\), using norm functoriality of reciprocity.

Write \(u=t(1+t^Hv)\), \(X=x_0(1+t^Kw)\), with
\(H=s/2+1/4,\ K=s/2-1/4\). Then \(H+K=s,\ 2H>s,\ K>2m\).
We use \(t=t_1^4\), a purely inseparable change with the same Weil group
and Frobenius. Set \(h=t^Hv,\ {z_{\rm c}}=t^Kw\). The two character variations
have ordinary terms \(\beta h\) and \(C {z_{\rm c}}\), since \(db/b=du/u\)
and \((1+h)^{-1}-1=h+O(h^2)\). The kernel variation is
\(\beta h+\beta h{z_{\rm c}}-C {z_{\rm c}}+O(t^{2H-s})\), as \(4-s\) is odd.
The linear terms cancel. After division by the centre the sheaf
extends lisse near the affine special plane with restriction
\(\mathcal L=\AS_\Psi(cvw)\),
\(c=\overline{t^s\beta}\ne0\).

The substitutions in \(u,X\) are affine automorphisms on
the generic plane. Smooth base change identifies the interior
nearby cycles with this special fibre. Lemma~\ref{rev-odd-chart}
gives the line \(\theta'(-1)\) in the restricted generic cohomology.

For \(s>4\) the first global transform at
\(X=\infty\) has the rank-four block \(W\) of slope \(s/4>1\) and a
possible tame contribution from \(b=0\). After tensoring with
\(\chi\), \(W\chi\) still has slope \(s/4\). Its inverse local
Fourier transform at \(b'=\infty\) has rank \(e\), slope \(s/e\).
The extra block has slope \(m\) for \(m>0\). For \(m>1\) it
transforms to slope \(m/(m-1)>s/e\), and for \(m\le1\) it
contributes no slope greater than one there. Finite \(X\)-points
give slopes at most one. For \(s=1,3\), only \(m=0\) occurs.
Here \(b'\) approaches zero, the original sheaf is tame at
\(b=\infty\), and its first transform at \(X=\infty\) is
\(\mathcal F^{(0,\infty)}R=W\). The wild part at \(b'=0\) is the
inverse local \((\infty,0)\) transform of \(W\chi\), again of rank
\(e\) and slope \(s/e\): finite \(X\)-points have locally acyclic
kernel in \(b'\), so all wild vanishing cycles there come from
\(X=\infty\).

Frobenius reciprocity gives a nonzero map from the induction of
\(\theta'(-1)\) to the isolated block. Its source is pure of slope
\(s/e\), and source and target both have rank \(e\).
Since \(\gcd(s,e)=1\), integrality of the Swan conductor of the image
forces the map to be an isomorphism. The splitting of
Lemma~\ref{rev-odd-chart} is Weil equivariant, and the radicial
parameter change preserves Frobenius. Thus the raw reverse
transform of \(\mathcal F_s(R)\otimes\chi\) on the indicated
slope is \(R'(-1)\), including its arithmetic action.
Applying the forward transform gives a common twist \((-1)\)
by Fourier inversion in characteristic two. Cancelling this twist
proves \eqref{eq:tame-pullback}. The two normalizing constants in
\eqref{eq:odd-candidate} are identical since \(s\) and \(k\)
are unchanged.

\begin{theorem}[Tame scalar covariance]
\label{thm:odd-tame-covariance}
Fix the data of Definition~\ref{def:odd-Fourier-data} and the parameter \(\Sigma\) of Proposition~\ref{prop:odd-fourier-construction}. Let \(\mu\) be a tame quasi-character of \(F^\times\), and apply \eqref{eq:odd-candidate} to the same \(E,\beta\) and the field character \(\xi_{\mathrm{odd}}(\mu\circ N_{E/F})\). The resulting Weil representation \(\Sigma_\mu\) is isomorphic to \(\Sigma\otimes\mu\), with its arithmetic action. Consequently all local factors of the tame scalar twist agree.
\end{theorem}
\begin{proof}
Remove the unramified part, using Proposition~\ref{prop:odd-fourier-covariance}. We may suppose \(\mu(T)=1\), so \(\mu\) has odd finite order. The twisted type has the same field and element and field character

\[
 \xi'_{\mathrm{odd}}=\xi_{\mathrm{odd}}(\mu\circ N_{E/F}).
\]

Its inducing character is \(\xi_{\mathrm{FT}}(\mu\circ N_{E/F})\).

Taking \(\chi=\mu\) in \eqref{eq:tame-pullback} gives
\(b'=b\) and the displayed change of inducing character.
Hence \(\Sigma_\mu\) and \(\Sigma\otimes\mu\) have isomorphic
irreducible inertia restrictions and the same arithmetic
action up to isomorphism.

One can also check the arithmetic action using only this inertia
comparison and the central factors.
By Proposition~\ref{prop:odd-full-determinant} their determinants
are both $\omega_\pi\mu^4$. For the logarithmic additive character,
Proposition~\ref{prop:odd-arithmetic-basic} applied to the two
field labels gives
\[
 \frac{\eps_F(1/2,\Sigma_\mu,\psi_F)}
      {\eps_F(1/2,\Sigma,\psi_F)}
       =\mu(N_{E/F}\beta)^{-1}.
\]
The quotient for $\Sigma\otimes\mu$ in place of $\Sigma_\mu$
is also a value of $\mu$, by the Deligne--Henniart variation
formula \cite[Theorem~4.6]{DeligneHenniart} applied to
$\mu-\mathbf1$ and $\Sigma$. The virtual representation $\mu-\mathbf1$ has dimension
zero and is tame, while $\Sigma$ has positive break $s_\Sigma/4$.
Both quotients thus have odd order. Their quotient has odd order
as well, so Lemma~\ref{lem:tame-fourier-arithmetic} proves the
asserted isomorphism. Theorem~\ref{thm:odd-standard-comparison}
applied to the twisted type gives its local factors for all
spectral parameters and additive characters.
\end{proof}

\begin{lemma}[Tame variation of scalar tests]
\label{lem:odd-scalar-tame-variation}
Let \(\pi,\Sigma\) be associated with fixed odd minimal
quartic type data of Definition~\ref{def:odd-Fourier-data}.
For every quasi-character \(\chi\) of \(F^\times\), the ratio
\[
 \frac{\eps_F(s,\Sigma\chi,\psi)}
      {\eps_F(s,\pi\otimes(\chi\circ\det),\psi)}
\]
is unchanged when \(\chi\) is multiplied by a tame
quasi-character.  This holds for every spectral parameter
and nontrivial additive character.
\end{lemma}
\begin{proof}
Unramified variation is the same on both sides, since both
twists have Swan conductor \(\max(s_\Sigma,4\Sw(\chi))\)
and trivial Euler factor.  It suffices to consider a
finite-order tame character \(\nu\).
The two positive breaks under consideration are distinct,
because \(s_\Sigma\) is odd.

Suppose first that the break of \(\chi\) exceeds
\(s_\Sigma/4\).  Apply \cite[Theorem~4.9]{DeligneHenniart}
to the wild representation \(\chi\) and the
dimension-zero virtual representations
\(\Sigma-4\mathbf1\), \(\nu-\mathbf1\).
Their largest breaks are \(s_\Sigma/4\) and zero,
whose sum is strictly less than \(\Sw(\chi)\).  Thus
\[
 \frac{\eps_F(1/2,\Sigma\chi\nu,\psi_F)}
      {\eps_F(1/2,\Sigma\chi,\psi_F)}
 =
 \left(
 \frac{\eps_F(1/2,\chi\nu,\psi_F)}
      {\eps_F(1/2,\chi,\psi_F)}
 \right)^4.
\]
The type formula \eqref{eq:odd-high-scalar} has exactly
this variation: the tame character is trivial on
\(N_{E/F}(1+\beta/C)\), where \(C\) is the ordinary coefficient of \(\chi\).

If the break of \(\chi\) is smaller than \(s_\Sigma/4\),
apply the same theorem with wild representation \(\Sigma\)
and virtual representations
\(\chi-\mathbf1\), \(\nu-\mathbf1\).  It gives
\[
 \frac{\eps_F(1/2,\Sigma\chi\nu,\psi_F)}
      {\eps_F(1/2,\Sigma\chi,\psi_F)}
   =\frac{\eps_F(1/2,\Sigma\nu,\psi_F)}
           {\eps_F(1/2,\Sigma,\psi_F)}
   =\nu(N_{E/F}\beta)^{-1}.
\]
The last equality is the already proved untwisted and
tame comparison.  In \eqref{eq:odd-low-scalar},
\(N_{E/F}(\beta+C)/N_{E/F}\beta\) is a principal unit,
so the type has the same variation.  This also covers
tame \(\chi\).  The common Swan conductor and determinant identity give all spectral and additive
parameters.
\end{proof}

\subsubsection{Translation at Swan conductor three}

\begin{lemma}[A translated local Fourier factor]
\label{lem:swan-three-translated-factor}
Let \(\theta\) be a quasi-character of \(k((b))^\times\) of positive odd Swan conductor \(s_\theta\), and put
\[
 W=\mathcal F_\Psi^{(0,\infty)}(\theta),\qquad
 U_a=W\otimes\AS_{\Psi,F}(a/T),\qquad a\in k^\times.
\]
Then, including the arithmetic Weil action,
\begin{equation}
\eps_F(1/2,U_a,\psi_F)
   =\eps_0(\theta,db)\,\theta(b+a)^{-1}.
 \label{eq:translated-fourier-factor}
\end{equation}
\end{lemma}
\begin{proof}
The proof uses Lemma~\ref{lem:loc-line} on the auxiliary projective line. We use the global Fourier transform with kernel \(\AS_\Psi(by)\) and shift \([1]\); its square is pullback by \(-1\), followed by the Tate twist \((-1)\) \cite[Section~1.2]{Laumon}. Write \(y=T^{-1}\), so its local kernel is \(\AS_\Psi(b/T)\).

First assume the quasi-character \(\theta\) has finite order. Extend it to a rank-one sheaf \(\mathcal L\) on \(\mathbb G_{m,b}\), lisse there and tame at infinity. Such an extension exists directly from Kummer and Artin--Schreier--Witt representatives: the wild part has a representative with poles only at zero, and is regular at infinity; the tame part is Kummer, and the unramified part is constant. Let \(V_\infty\) be its germ at infinity, write \(t_\infty=b^{-1}\), and put
\[
 \rho=V_\infty(t_\infty),\qquad
 A_\theta=\eps_0(\theta,db),\qquad
 A_\infty=\eps_0(V_\infty,dt_\infty).
\]
For \(a\in k^\times\), let \(\lambda_a\) denote the geometric Frobenius value on its fiber \(\mathcal L_{\bar a}\). Equation \eqref{eq:loc-fibre} applied to the rational function \(b+a\) gives
\begin{equation}
\lambda_a=\rho\,\theta(b+a)^{-1}.
 \label{eq:translated-reciprocity}
\end{equation}
Indeed the only nontrivial local factors are \(\theta(b+a)\) at zero, \(\lambda_a\) at the zero \(b=a\), and \(\rho^{-1}\) at infinity; the principal unit in the last factor is killed by tameness. Separately the uniformizer identity in \S\ref{loc:punctures} gives \(\rho=\theta(b)\).

Let
\[
 \mathcal H_\theta=H_c^1(\mathbb G_{m,\bar k},\mathcal L),
 \qquad D_\theta=\det(\operatorname{Frob}_k;\mathcal H_\theta).
\]
Its dimension is \(s_\theta\) by the Euler-characteristic formula; compact cohomology in degrees zero and two vanishes, since \(\mathcal L\) is geometrically nontrivial and wild at zero. The identity \eqref{eq:loc-line} on \(\mathbb P^1\), for extension by zero at both endpoints and differential \(db\), gives
\begin{equation}
-D_\theta=q^{-1}\rho^{-2}A_\theta A_\infty.
 \label{eq:rank-one-geometric-product}
\end{equation}
The sign on the left is \((-1)^{s_\theta}=-1\). On the right the global rank factor is \(q\), while the differential at infinity is \(-t_\infty^{-2}dt_\infty\), contributing \(q^{-2}\rho^{-2}\). This uses Lemma~\ref{lem:loc-line}; the sign \(-1\) in the differential has trivial character value in characteristic two.

Let \(j:\mathbb G_m\hookrightarrow\mathbb A^1\). Wild inertia
at zero has no invariants on \(\mathcal L\), so \(j_!\mathcal L[1]\)
is the simple middle extension. Its Fourier transform is simple
by \cite[Corollary~1.3.2.4]{Laumon}. It has nonzero generic rank
\(s_\theta+1\) by the Euler characteristic formula, hence is
\(j_*\mathcal M[1]\) with the ordinary direct image at zero.
Indeed, the original infinity germ is tame, so the transform
is lisse away from zero up to shift and its germ at infinity
is just \(W\) by \cite[\S\S2.3--2.4]{Laumon}.
At the dual origin let \(N_0\) be the nearby germ. There is an exact sequence of arithmetic representations
\begin{equation}
0\longrightarrow\mathcal H_\theta
  \longrightarrow N_0
  \longrightarrow V_0
  \longrightarrow0,
 \qquad V_0=\mathcal F_\Psi^{(\infty,0)}(V_\infty).
 \label{eq:fourier-zero-stalk}
\end{equation}
Indeed the stalk of the transformed perverse sheaf at zero is
\(R\Gamma_c(\mathbb G_{m,\bar k},\mathcal L)[2]\), with only
\(\mathcal H_\theta\) in degree \(-1\). Thus the degree-zero stalk
term at the right of the vanishing-cycle sequence is zero.
By \cite[2.3.2.1 and 2.4.2.1--3]{Laumon} the degree \(-1\)
vanishing cycles come entirely from infinity, where the two shifts
give \(R^1\Phi\) for the kernel \(\AS_\Psi(y/t_\infty)\).
This identifies the quotient with \(V_0\) without a Tate twist. In particular the stalk term is retained even if the tame monodromy of \(N_0\) is not semisimple.

The rank-one \((\infty,0)\) identities of Corollary~\ref{cor:loc-small} give
\[
 \det V_0(y)=-q\rho^2 A_\infty^{-1},\qquad
 \eps_0(V_0,dy)=-q\rho.
\]
Consequently differential change gives
\[
 \eps_0(V_0,dy/y)=A_\infty/(q\rho).
\]
For any unramified line, its modified epsilon factor for \(dy/y\) is \(-q^{-1}\), independently of its Frobenius eigenvalue. Multiplicativity of \(\eps_0\) in \eqref{eq:fourier-zero-stalk}, followed by the stalk correction, therefore gives the local epsilon factor at the dual origin:
\begin{equation}
\eps\bigl(\mathbb A^1_{(0)},j_*\mathcal M,dy/y\bigr)
  =\frac{(-q^{-1})^{s_\theta} A_\infty}{-q\rho D_\theta}
  =q^{-(s_\theta+1)}\frac{A_\infty}{\rho D_\theta}.
 \label{eq:fourier-zero-local-factor}
\end{equation}
Here the notation on the left includes the germ and stalk of this constructible sheaf. The division by \(\det(-\operatorname{Frob};\mathcal H_\theta)=-D_\theta\) is essential; the local epsilon factor $\eps(\cdot,\psi)$ normalized in Definition~\ref{def:local-conductors} is not simply multiplicative across an arbitrary tame extension.

Twist \(j_*\mathcal M\) by \(\AS_\Psi(ay)\). Its origin germ and stalk are unchanged, with arithmetic specialization one. Fourier inversion at the nonzero point \(a\) gives the complete compact cohomology:
\begin{equation*}
R\Gamma_c\bigl(\mathbb A^1_{\bar k},
         j_*\mathcal M\otimes\AS_\Psi(ay)\bigr)
       =\mathcal L_{\bar a}(-1)[-1].
 \end{equation*}
Indeed the two Fourier shifts and the involution are exactly those fixed above; \(-a=a\) in characteristic two. Its geometric Frobenius eigenvalue in degree one is \(q\lambda_a\), so its global epsilon factor is \(-q\lambda_a\).

We apply the identity \eqref{eq:loc-line} again, now with differential \(dy/y\), the displayed sheaf on \(\mathbb A^1\), and extension by zero at infinity. There are only the two endpoint factors. The rank factor \(q^{s_\theta+1}\) cancels the \(q^{-(s_\theta+1)}\) in \eqref{eq:fourier-zero-local-factor}, giving
\[
 \eps_0(U_a,dT/T)
   =-q\lambda_a\,\frac{\rho D_\theta}{A_\infty}
   =A_\theta\,\frac{\lambda_a}{\rho}
   =A_\theta\theta(b+a)^{-1},
\]
where the last equalities use \eqref{eq:rank-one-geometric-product} and \eqref{eq:translated-reciprocity}. Every auxiliary Frobenius determinant has cancelled.

Finally \(W\) has rank \(s_\theta+1\) and slope
\(s_\theta/(s_\theta+1)<1\), so \(U_a\) has equal rank and
Swan conductor \(s_\theta+1\). For the logarithmic differential,
the conversion factor from Laumon's modified constant to the
central normalized factor is
\(q^{(\Sw U_a-\dim U_a)/2}=1\).
This proves \eqref{eq:translated-fourier-factor} for finite-order \(\theta\).

For a general quasi-character, divide by its unramified part and apply the finite-order case. An unramified twist with uniformizer value \(z\) multiplies \(A_\theta\) by \(z^{s_\theta+1}\) and does not change \(\theta(b+a)\), since \(b+a\) is a unit. On the left the Fourier functor commutes with the unramified twist, and \(U_a\) has logarithmic epsilon exponent \(s_\theta+1\). Both sides therefore acquire exactly \(z^{s_\theta+1}\). This restores the quasi-character.
\end{proof}

\begin{proposition}[Scalar comparison at Swan conductor three]
\label{prop:swan-three-scalar-comparison}
Let \(\pi\) arise from the fixed data of Definition~\ref{def:odd-Fourier-data} with \(s_\Sigma=3\), and let \(\Sigma\) be its normalized Fourier parameter. Then for every quasi-character \(\chi\) of \(F^\times\) of Swan conductor at most one, every spectral parameter, and every nontrivial additive character, the scalar local factors of \(\pi\) and \(\Sigma\) agree.
\end{proposition}
\begin{proof}
First take \(\chi=\AS_{\Psi,F}(a/T)\), \(a\in k^\times\). Here the tame inducing degree is one, so \(E=B=k((b))\), \(b=T\beta\), and
\[
 \theta=\xi_{\mathrm{odd}}\AS_{\Psi,E}(-\beta),
 \qquad
 \Sigma=\unr_F(-q^{-1/2})
                 \mathcal F_\Psi^{(0,\infty)}(\theta).
\]
Proposition~\ref{prop:odd-arithmetic-basic} gives
\(\eps_0(\theta,db)=q^2\xi_{\mathrm{odd}}(T)\). Since the twisted quartic has Swan four, Lemma~\ref{lem:swan-three-translated-factor} and \((-q^{-1/2})^4=q^{-2}\) give
\begin{equation}
\eps_F(1/2,\Sigma\otimes\chi,\psi_F)
      =\frac{\xi_{\mathrm{odd}}(T)}{\theta(b+a)}.
 \label{eq:swan-three-scalar-factor}
\end{equation}

On the type side use \eqref{eq:odd-high-scalar} with \(m=1\) and \(C=a/T\). Lemma~\ref{lem:odd-rank-one-integral} gives central rank-one factor one, since \(\chi(a/T)=\psi_F(a/T)=1\). Also
\[
 \xi_{\mathrm{odd}}(\beta+C)^{-1}
     =\frac{\xi_{\mathrm{odd}}(T)}{\xi_{\mathrm{odd}}(b+a)},
 \qquad P_C/C^4=N_{E/F}(1+b/a).
\]
Norm functoriality of Artin--Schreier characters, including for inseparable \(E/F\), gives
\[
 \chi\bigl(N_{E/F}(1+b/a)\bigr)
   =\Psi\Res_E \frac{a\,db}{T(a+b)},
 \qquad
 \AS_{\Psi,E}(\beta)(b+a)
   =\Psi\Res_E \frac{b\,db}{T(a+b)}.
\]
Their product is \(\Psi\Res_E(db/T)
=\psi_F(\Tr_{E/F}\beta)\), because
\(db/T=d\beta+\beta\,dT/T\). Substitution in \eqref{eq:odd-high-scalar} yields precisely the right side of \eqref{eq:swan-three-scalar-factor}. No ordinary approximation of either value at \(b+a\) has been made.

The conductors on both sides give the same spectral power, and Proposition~\ref{prop:odd-full-determinant} supplies all additive characters. Both Euler factors are one. To include tame and unramified multiples, substitute the explicitly tame-twisted type data into the preceding Godement--Jacquet formula and then apply Theorem~\ref{thm:odd-tame-covariance}. Every Swan-one quasi-character is a tame and unramified multiple of one of these Artin--Schreier characters.
\end{proof}

\section{Arithmetic Fourier identities for scalar twists}\runningguide{Part \thepart\quad\S\thesection\qquad Arithmetic Fourier identities for scalar twists}
\label{rev-odd-small}

The scalar comparison uses one arithmetic convolution identity for
every scalar Swan conductor greater than one.  We first establish that
identity, its quadratic Gauss factor, and the specialization and norm
calculations needed to evaluate it.  Variation of local constants then
reduces the remaining comparison to ordinary coefficients.

The rank of the scalar Fourier transform increases with its Swan
conductor. The cubic and quintic inducing fields are tame, while
the quartic calculation uses wild restriction.

\subsection{Convolution and quadratic Gauss factors}

\begin{lemma}[The arithmetic Fourier transform of a quadratic Witt character]
\label{lem:quadratic-witt-fourier}
Let \(\chi\) be a quasi-character of \(F^\times\) of Swan conductor
two with \(\chi(T)=1\) and \(\chi|_{k^\times}=1\), and define
\(c\in k^\times\) by
\[
 \chi(1+zT^2)=\Psi(cz)\qquad(z\in k).
\]
Let \(\mathcal C\) be its rank-one Artin--Schreier--Witt sheaf
on \(\mathbb A^1_y\), rigidified to have trivial arithmetic
fiber at zero.  For the Fourier kernel \(\AS_\Psi(by)\), one has
the arithmetic isomorphism
\[
 \mathcal F_\Psi(\mathcal C[1])
 \simeq
 \unr\!\left(-q^{1/2}
                 \eps_F(1/2,\chi,\psi_F)\right)
          \otimes\mathcal C(b/c)^{-1}[1],
\]
where the unramified factor denotes a constant Weil line.
\end{lemma}
\begin{proof}
Use the Lang construction and the criterion for arithmetic
isomorphism of lines on affine space proved in
Lemma~\ref{lem:stationary-witt-line}.

We apply Lemma~\ref{lem:stationary-witt-line} with \(n=1\).
The sheaf \(\mathcal C\) is the line \(\mathcal Q\) there
by the reciprocal-polynomial formula of
Lemma~\ref{lem:rank-one-extension-traces}. The Witt law gives
\[
 \mathcal Q(y)\otimes\AS_\Psi(by)
   \simeq\mathcal Q(y+b/c)\otimes\mathcal Q(b/c)^{-1}.
\]
This is the translation in the proof of
\cite[Lemma~13.3]{UedaLFT}, with the linear character retained.
Integration in \(y\) gives the asserted variable line and the
constant eigenvalue \(-\sqrt q\,G\). In the Tate integral centred
at \(c/T^2\) the character and additive prefactors are one.
The remaining normalized sum is
\(q^{-1/2}\sum_{t\in k}\chi(1+tT)^{-1}=G\).
This identifies the constant without a determinant comparison.
\end{proof}

\begin{lemma}[An arithmetic local Fourier convolution identity]
\label{lem:gaussian-fourier-factor}
Let \(F=k((T))\) have characteristic two, let \(B=k((x_B))\),
where \(x_B=b^{-1}\), and let \(E/B\) be a totally ramified tame
extension of odd degree \(e_{\mathrm{FT}}\).
For a quasi-character \(\theta\) of \(E^\times\) of Swan conductor
\(e_{\mathrm{FT}}+4\), put
\[
 R=\Ind_{W_E}^{W_B}\theta,\qquad
 W=\mathcal F_\Psi^{(\infty,\infty)}R.
\]
Let \(\chi\) be a quasi-character of \(F^\times\) of Swan conductor
\(m>1\), trivial on \(k^\times\), with \(\chi(T)=1\), and put
\(H_\chi=\mathcal F_\Psi^{(\infty,\infty)}\chi\).
If \(c_m\in k^\times\) is the leading residue of an ordinary
coefficient \(C_\chi=c_mT^{-m}(1+O(T))\), then
\begin{equation}
\begin{split}
 \eps_0(W\chi,dT/T)
 ={}&\det W(T)^m\det R(c_m)^{-1}
          \eps_0(\chi,dT/T)^{-2e_{\mathrm{FT}}}\\
 &{}\times
 \frac{\eps_0(R\otimes H_\chi,dx_B)}
      {\eps_0(R,dx_B)^{m-1}}.
\end{split}
\label{eq:fourier-convolution-factor}
\end{equation}
\end{lemma}
\begin{proof}
We use the Fourier kernel \(\AS_\Psi(by)\), where \(y=T^{-1}\),
and the shift \([1]\) fixed in the preceding Fourier calculations.
The normalized quasi-character \(\chi\) extends to its rank-one
Artin--Schreier--Witt sheaf \(\mathcal C\) on the affine \(y\)-line,
with trivial arithmetic fiber at zero.  Write
\[
 \mathcal F_\Psi(\mathcal C[1])=\mathcal G[1],\qquad
 n=m-1,\qquad E_\chi=\eps_0(\chi,dT/T),\qquad
 A_R=\eps_0(R,dx_B).
\]
The sheaf \(\mathcal G\) is lisse on the affine \(b\)-line, of
rank \(n\), and its infinity germ is \(H_\chi\).  Its fiber at zero is \(H_c^1(\mathbb A^1_{\bar k},\mathcal C)\).
Let \(D_\chi\) be the Frobenius determinant of this
\(n\)-dimensional space. The two formulas of
Lemma~\ref{lem:loc-line} and Lemma~\ref{rem:fourier-infinity-determinant} give
\[
 (-1)^nD_\chi=q^{-1}\eps_0(\chi,dT)=E_\chi,\qquad
 \det H_\chi(x_B)=(-1)^nE_\chi=D_\chi.
\]
Here \(\chi(T)=1\) is essential.  The determinant formula uses
the exponent explained after
\eqref{eq:odd-fourier-arithmetic-identities}.

Choose an inverse uniformizer \(z\) of \(E\) such that
\(b=\lambda z^{e_{\mathrm{FT}}}\), with \(\lambda\in k^\times\).
Such a choice exists by extraction of an odd root of a
principal unit.  Extend \(\theta\) to a rank-one sheaf on the
\(z\)-torus, tame at zero, and push it forward to the
\(b\)-torus.  Denote the resulting sheaf by \(\mathcal R\)
and its tame zero germ by \(V\).  Put
\[
 \rho=\det R(x_B)=\det V(b),\qquad A_V=\eps_0(V,db).
\]
These determinant values, and
\(\det V(c_m)=\det R(c_m)^{-1}\), follow from rank-one
reciprocity.  If \(j:\mathbb G_m\hookrightarrow\mathbb A^1\),
then
\(\mathcal F_\Psi(j_!\mathcal R[1])=\mathcal M[1]\),
where \(\mathcal M\) is lisse on the entire dual affine line.
Indeed for both \(\mathcal G\) and \(\mathcal M\) a finite linear
twist preserves the unique slope at infinity, respectively
\(m\) and \(1+4/e_{\mathrm{FT}}\), both greater than one.
Thus \(H_c^2\) vanishes by duality, and \(H_c^0\) vanishes on
the affine line and the torus, respectively. The Euler formula
gives constant \(H_c^1\) dimensions \(m-1\) and \(e_{\mathrm{FT}}+4\),
the latter using tameness at zero. With the two shifts these
fibres occur in degree \(-1\). By perverse exactness as after
Lemma~\ref{rev-odd-chart}, specialization from each closed stalk
to the geometric generic stalk is injective, hence bijective.
This proves lissity including at zero.
Stationary phase \cite[Sections~2.3--2.4]{Laumon} gives its infinity germ as
\[
 W\oplus W_0,\qquad W_0=\mathcal F_\Psi^{(0,\infty)}V.
\]
Fubini identifies the compact cohomology of
\(\mathcal M\otimes\mathcal C\) with that of
\(\mathcal R\otimes\mathcal G\), with no residual shift or
Tate twist.  Write \(Q\) for their common global epsilon
factor, including its sign.

On the \(b\)-line with differential \(db\), the factor at
zero is \(D_\chi^{e_{\mathrm{FT}}}A_V^n\).
At infinity, the change \(db=-x_B^{-2}dx_B\) contributes
\(q^{-2e_{\mathrm{FT}}n}\rho^{-2n}
D_\chi^{-2e_{\mathrm{FT}}}\).
Including the global rank factor therefore gives
\[
 Q=q^{-e_{\mathrm{FT}}n}\rho^{-2n}
      D_\chi^{-e_{\mathrm{FT}}}A_V^n
      \eps_0(R\otimes H_\chi,dx_B).
\]
On the dual line, the differential
\(dy=-T^{-1}(dT/T)\) cancels the global rank factor, and hence
\[
 Q=[\det W(T)\det W_0(T)]^{-1}
       \eps_0(W\chi,dT/T)\eps_0(W_0\chi,dT/T).
\]
The tame twisting formula
\cite[Theorem~4.6 and Lemma~4.7]{DeligneHenniart} gives
\[
 \eps_0(W_0\chi,dT/T)
       =\det W_0(C_\chi)^{-1}E_\chi^{e_{\mathrm{FT}}}.
\]
The arithmetic Fourier determinant formulas give
\[
 \det W_0(T)=(-1)^{e_{\mathrm{FT}}}A_V,\qquad
 \det W(T)=q^{-e_{\mathrm{FT}}}\rho^{-2}A_R.
\]
Moreover,
\(\det W_0(c_m)=\det V(c_m)=\det R(c_m)^{-1}\).
Indeed the simultaneous change $b'=c_m b$, $T'=c_m T$ preserves
the Fourier kernel. The signed determinant identity at $T'$
therefore gives
\[
 \det W_0(c_m)
 =\eps_0(V,db')/\eps_0(V,db)=\det V(c_m).
\]  Substituting these identities and
\(D_\chi=(-1)^nE_\chi\) into the two expressions for \(Q\)
cancels the common sign
\((-1)^{e_{\mathrm{FT}}n}\) and proves
\eqref{eq:fourier-convolution-factor}.

For the specialization \(m=2\), use \(c=c_2\) from
Lemma~\ref{lem:quadratic-witt-fourier} and define
\[
 \iota_c:k((x_B))\longrightarrow k((T)),\qquad
 \iota_c(x_B)=T/c,\qquad \chi^*=\chi\circ\iota_c,
\]
\[
 g=-q^{1/2}\eps_F(1/2,\chi,\psi_F),\qquad
 \eta_{\mathrm G}=\unr(g)(\chi^*)^{-1}.
\]
That lemma gives \(H_\chi=\eta_{\mathrm G}\) and
\(E_\chi=-g\).  Thus \eqref{eq:fourier-convolution-factor}
becomes
\begin{equation}
 \eps_0(W\chi,dT/T)
 =\det W(T)^2g^{-2e_{\mathrm{FT}}}\det R(c)^{-1}
       \frac{\eps_0(R\eta_{\mathrm G},dx_B)}{A_R}.
 \label{eq:gaussian-fourier-factor}
\end{equation}
This is the Gaussian specialization \(m=2\) of
\eqref{eq:fourier-convolution-factor}.

All arithmetic values of the inducing quasi-character have
been retained.  Equivalently, one may first take \(\theta\)
of finite order and then restore an arbitrary unramified
scalar \(z\) on \(R\).  The determinant in
\eqref{eq:fourier-convolution-factor} contributes \(z^{4m}\);
the epsilon quotient contributes
\[
 z^{\max((m-1)(e_{\mathrm{FT}}+4),\,e_{\mathrm{FT}}m)
             -(m-1)(e_{\mathrm{FT}}+4)}.
\]
Their product is
\(z^{\max(e_{\mathrm{FT}}+4,\,4m)}\), the logarithmic
epsilon exponent on the left.  The normalization imposed
on the scalar test \(\chi\) remains part of the statement.
\end{proof}

\subsubsection{The quadratic Gauss sign}

\begin{lemma}[The sign of a quadratic Witt Gauss sum]
\label{lem:quadratic-witt-gauss-parity}
Let \(\chi\) satisfy the hypotheses of
Lemma~\ref{lem:quadratic-witt-fourier}, and write \(q=2^{f_{\mathrm{res}}}\).
For every positive odd integer \(e\),
\begin{equation}
 (-1)^{f_{\mathrm{res}}(e^2-1)/8}
 \eps_F(1/2,\chi,\psi_F)^e
 q^{-1/2}\sum_{a\in k}\chi(1+aT)^e=1.
 \label{eq:quadratic-witt-gauss-parity}
\end{equation}
\end{lemma}
\begin{proof}
Put \(Q_\chi(a)=\chi(1+aT)\) and
\(\eps_\chi=\eps_F(1/2,\chi,\psi_F)\).
The exact multiplication law in \(U_F^1/U_F^3\) gives
\[
 Q_\chi(a+b)=Q_\chi(a)Q_\chi(b)\Psi(cab),\qquad
 Q_\chi(a)^2=\Psi(ca^2).
\]
The rank-one Gauss integral with coefficient \(c/T^2\) is
\(\eps_\chi=q^{-1/2}\sum_a Q_\chi(a)^{-1}\);
its constant character and additive factors are one.
Lemma~\ref{lem:stationary-witt-line} at \(n=1\) now gives
\(|\eps_\chi|=1\) and \(\eps_\chi^4=(-1)^{f_{\mathrm{res}}}\).
Since \(Q_\chi\) takes values in fourth roots of unity,
\[
 q^{-1/2}\sum_aQ_\chi(a)^e
 =\begin{cases}
   \eps_\chi^{-1},&e\equiv1\pmod4,\\
   \eps_\chi,&e\equiv3\pmod4.
  \end{cases}
\]
The parity of \((e^2-1)/8\) is respectively that of
\((e-1)/4\) or \((e+1)/4\).  This proves
\eqref{eq:quadratic-witt-gauss-parity}.
\end{proof}

\subsection{Specialization and interchange of norms}

\begin{lemma}[A compact-support specialization injection]
\label{lem:scalar-four-specialization}
Let \(\mathcal S=\operatorname{Spec}k[[t]]\), and let \(\mathcal P\) be a lisse
\(\overline{\mathbf Q}_\ell\)-sheaf on \(\mathbb A^1_{\mathcal S}\), where
\(\ell\ne\operatorname{char}k\).  There is a natural arithmetic injection
\[
 H_c^1(\mathbb A^1_{\bar k},\mathcal P_0)
 \hookrightarrow
 H_c^1(\mathbb A^1_{\overline{k((t))}},\mathcal P_{\bar\eta}),
\]
where the group on the left has its unramified \(W_{k((t))}\)-action.
\end{lemma}
\begin{proof}
Choose a stable lattice over the integers of a finite coefficient
field, and work first with its reductions modulo successive powers
of the maximal ideal, still denoted by \(\mathcal P\).
Let \(j:\mathbb A^1_{\mathcal S}\hookrightarrow\mathbb P^1_{\mathcal S}\) and put
\(\mathcal F=j_!\mathcal P\).  Smooth base change identifies
\(R^0\Psi\mathcal F\) with \(\mathcal P_0\) on the finite locus of the
special fiber.  Its stalk at infinity is the space of sections of
\(j_!\mathcal P_{\bar\eta}\) on the strict-local geometric generic
fiber at infinity.  This is a smooth local tube, and its puncture by
the horizontal infinity section is connected.  Indeed smooth local
acyclicity for the constant sheaf gives connectedness of the geometric
generic tube, and smoothness gives normality; the puncture of this
one-dimensional smooth local tube remains connected.  This can also
be seen in an \(\acute{e}\)tale local coordinate from the punctured
smooth disc.  A locally constant section on the puncture which extends
by zero across the horizontal section vanishes on a neighborhood of
that section, hence everywhere.  Thus
\[
 R^0\Psi\mathcal F=j_!\mathcal P_0.
\]
By proper base change, the nearby-cycle spectral sequence with
second page
\[
 E_2^{a,b}=H^a(\mathbb P^1_{\bar k},R^b\Psi\mathcal F)
\]
converges to
\(H_c^{a+b}(\mathbb A^1_{\overline{k((t))}},\mathcal P_{\bar\eta})\).
No differential enters or leaves \(E_2^{1,0}\) or its successors.
The edge map is therefore the asserted injection.  All these maps are
Galois equivariant, and inertia acts trivially on
\(R^0\Psi\mathcal F=j_!\mathcal P_0\).  This also proves the assertion
about the arithmetic action. We use proper base change on the
compactification with the extension by zero, as in
\cite[Exp.~XIII, (2.1.7.1) and 2.1.8]{SGA7II}.
The edge injections commute with reduction of coefficients.
Taking inverse limits preserves injectivity and computes the two
integral cohomology groups since the finite-coefficient groups
are finite. Inverting \(\ell\) and extending coefficients gives
the stated map, independently of the lattice by comparison
inside a common lattice.
\end{proof}

\begin{lemma}[A quartic norm interchange]
\label{lem:scalar-four-weierstrass-norm}
Let \(e\) be odd, and let
\(T(u)=a_Eu^4+\cdots\in u^4k[[u]]\), with \(a_E\ne0\).
For independent indeterminates \(z,v\), the finite-free norms satisfy
\[
 N_{u^e=v}(1+z/T(u))
 =z^ev^{-4}J_e(z,v)N_{T(u)=z}(1+vu^{-e}),
\]
where the unit correction has expansion
\begin{equation}
 J_e(z,v)=a_E^{-e}
 \bigl(1+[u^e](1/T(u))zv+zv(z,v)k[[z,v]]\bigr).
 \label{eq:scalar-four-weierstrass-correction}
\end{equation}
The quartic algebra is allowed to be inseparable.
\end{lemma}
\begin{proof}
Write its Weierstrass preparation as
\[
 T(u)+z=\mathcal U(u,z)\mathcal P(u,z),
\]
where \(\mathcal P\) is monic of degree four, its lower coefficients
belong to \(zk[[z]]\), and \(\mathcal U\) is a unit. Put
\[
 \mathcal N_v f=\prod_{\zeta^e=1}f(\zeta v^{1/e},z),\qquad
 J_e(z,v)=\mathcal U(0,z)^{-e}
       \frac{\mathcal N_v\mathcal U(u,z)}{\mathcal N_v\mathcal U(u,0)},
 \qquad h_e=[u^e](1/T(u)).
\]
The two polynomial norm identities to be used are
\begin{equation}
 \begin{split}
 \mathcal N_v(T(u)+z)
 &=\mathcal N_v\mathcal U(u,z)
    \bigl(z/\mathcal U(0,z)\bigr)^eN_{T(u)=z}(1+vu^{-e}),\\
 \mathcal N_vT(u)&=v^4\mathcal N_v\mathcal U(u,0).
 \end{split}
 \label{eq:scalar-four-norm-interchange}
\end{equation}
At \(z=0\), the prepared factors are
\[
 \mathcal P(u,0)=u^4,\qquad
 \mathcal U(u,0)=T(u)/u^4.
\]
The constant coefficient of \(\mathcal P\) is
\(z/\mathcal U(0,z)\).  Interchange the two monic polynomial norms
in the resultant of \(\mathcal P(u,z)\) and \(u^e+v\).
This proves the first identity in
\eqref{eq:scalar-four-norm-interchange}; the second follows at
\(z=0\).  Resultants count inseparable roots with multiplicity, so
separability of the quartic extension is unnecessary.

The definition gives
\(J_e(z,0)=J_e(0,v)=a_E^{-e}\).  Hence
\(J_e/a_E^{-e}-1\) is divisible by \(zv\).  Put
\[
 h(u)=\left.\frac{\partial\mathcal U/\partial z}
                    {\mathcal U}\right|_{z=0}.
\]
Differentiating the preparation at \(z=0\) gives
\[
 1/T(u)=h(u)+u^{-4}
          \left.\frac{\partial\mathcal P}{\partial z}\right|_{z=0}.
\]
The polynomial derivative has degree at most three, so \(h(u)\)
is the nonnegative-power part of \(1/T(u)\).  The logarithmic
\(z\)-derivative of \(J_e\), at zero, is
\[
 -e h(0)+\Tr_{u^e=v}h(u)
       =\sum_{j\ge1}h_{ej}v^j.
\]
The trace kills exponents not divisible by \(e\), and the odd integer
\(e\) equals one in \(k\).  Thus the coefficient of \(zv\) is
\(h_e\), proving \eqref{eq:scalar-four-weierstrass-correction}.
\end{proof}

\subsection{Variation of local constants and ordinary coefficients}
\label{rev-odd-notation}
Let \(\Sigma\) be the normalized Fourier parameter of the supercuspidal representation \(\pi\) in \eqref{eq:odd-candidate}. Write \(s\) for its odd Swan conductor. A character of \(F^\times\) has integral Swan conductor \(m\), so the two breaks \(s/4\) and \(m\) are distinct.  We apply Proposition~\ref{prop:odd-full-determinant}, Theorem~\ref{thm:odd-standard-comparison}, and the arithmetic convolution identities \eqref{eq:odd-fourier-epsilon-zero}--\eqref{eq:odd-fourier-epsilon-infinity}; the analytic formulas are \eqref{eq:odd-low-scalar}--\eqref{eq:odd-high-scalar} of Lemma~\ref{lem:odd-scalar-gj}.  All measures are the self-dual measures used in the scalar comparison, and reciprocity is geometric.

\subsubsection{Finite differences of local constants}\label{rev-odd-variation}

\begin{lemma}[Finite differences below the last break]\label{rev-odd-variation-result}

For scalar directions \(\mu_1,\ldots,\mu_n\), put
\(\mu_I=\prod_{i\in I}\mu_i\), and write
\[
 \Delta_n f=\prod_{I\subseteq\{1,\ldots,n\}}
        f(I)^{(-1)^{n-|I|}}.
\]
Let \(V\) be an irreducible Weil representation of positive break \(h\)
with finite inertia, and suppose the directions have finite order and
break at most \(j<h\). If \(n\ge2\) and \(n(h-j)>h\), then
\begin{equation}\label{rev-odd-eq-5-1}
 \Delta_n\eps(V\mu_I,\psi)=1.
\end{equation}
All twists have the same conductor. It suffices to work at the central
spectral parameter with one fixed nontrivial additive character.

\end{lemma}
\begin{proof}
We may replace \(j\) by \(\max(j,0)\) since \(n\ge2\).
For rank one, write \(R\) for the integral
Swan of the character \(\eta\), \(0\le J<R\) for an integral upper bound for
the directions, and \(\pp^b\) for the annihilator of the integer ring under
\(\psi(xy)\). Put \(l=\lceil R/2\rceil\),
\(t=\lfloor R/2\rfloor+1\). Choose \(c\) representing \(\eta(1+y)\)
as \(\psi(cy)\) on \(\pp^t\), with \(v(c)=b-R-1\).
For each direction choose \(d_i\) with \(v(d_i)\ge b-J-1\) so that
\(\mu_i(1+y)=\psi(d_i y)\) already on \(\pp^l\).
This last restriction is additive modulo \(\pp^{J+1}\) since
\(2l\ge R>J\). Additive duality on that finite quotient gives the required
coefficient, including \(d_i=0\) for a trivial restriction.

Set \(c_I=c+\sum_{i\in I}d_i\). Averaging the Tate integral on \(U^t\)
forces the integration variable into \(c_I U^l\), since
\(R+1-t=l\). Its dependence on \(I\) is exactly
\[
 (\eta\mu_I)(c_I)^{-1}\psi(c_I).
\]
Indeed the remaining integral on \(\pp^l\) has integrand
\((\eta\mu_I)(1+y)^{-1}\psi(c_I y)=\eta(1+y)^{-1}\psi(cy)\).
The valuation of \(c_I\), hence every measure and absolute-value factor,
is constant. For even \(R\) the displayed common integral contains the quadratic Gauss factor, and that factor occurs in each epsilon factor before the finite difference is taken.

For increments \(x_i\in \pp^d\), \(d>0\), one has
\begin{equation}\label{rev-odd-eq-5-2}
 \prod_I(1+\textstyle\sum_{i\in I}x_i)^{(-1)^{n-|I|}}
           \in 1+\pp^{nd}.
\end{equation}
As a power series in the increments, the product becomes 1 after setting
any one of them equal to zero. Subtracting 1 therefore gives a multiple
of \(x_1\cdots x_n\). We apply this with \(d=R-J\) to the ratios \(d_i/c\).
The fixed character \(\eta\) is trivial on the resulting product since
\(n(R-J)>R\). In the factors containing \(\mu_i\), fix \(i\in I\) and
divide the argument by \(c+d_i\). The other \(n-1\) increments give
depth \((n-1)(R-J)>J\). Finally the additive factor has trivial second
and higher multiplicative differences. This proves the rank-one formula.

For the passage to arbitrary rank, an unramified twist makes \(V\) finite:
a power of Frobenius centralizes finite inertia and acts by a scalar by
irreducibility. Removing that twist has no effect on the alternating
product because the conductors are constant. Take the joint finite
Galois quotient \(G\) for this representation and the directions. Its
last upper group \(A=G^h\) is abelian, \(G^{h+}=1\), and all \(A\)-weights
of \(V\) are nontrivial. Choose a weight \(\alpha\) and its stabilizer
\(S\). By Clifford theory, \(V\) is induced from its \(\alpha\)-weight
space on \(S\). The image \(Z\) of \(A\) in \(S/\ker\alpha\) is central,
and the weight space has central character \(\alpha\).

Apply integral Brauer induction on \(S/\ker\alpha\) and take the
\(\alpha\)-part for \(Z\). Indeed, for a linear character \(\lambda\)
of a subgroup \(D\), first induce to \(DZ\). This gives the sum of
the extensions \(\lambda(d)\rho(z)\) on \(dz\), one for each
character \(\rho\) of \(Z\) agreeing with \(\lambda\) on \(D\cap Z\).
After further induction the projection retains just the term with
\(\rho=\alpha\), if present. Inflation and transitivity thus express
\(V\) as an integral virtual sum of inductions of linear characters
on subgroups \(H\supset A\), each nontrivial on \(A\).

Let \(L\) be the field of such a subgroup in the common Galois extension.
The upper index change \(p(v)\) characterized by
\(H^{p(v)}=H\cap G^v\) is increasing and convex, with \(p(0)=0\).
Indeed, at a common lower index \(x\) its slope is
\([G_0:G_x H_0]\), by compatibility of lower numbering with subgroups.
The inducing character has break exactly \(R=p(h)\). The restricted
directions have integral breaks bounded by \(J=\lfloor p(j)\rfloor\).
Convexity gives \(J/R\le j/h\), hence \(n(R-J)>R\).
The rank-one calculation applies over every such \(L\) with the trace
pullback of \(\psi\). Induction of epsilon factors contributes the same
induction constant at every vertex, which cancels since the alternating
exponents sum to zero. This proves \eqref{rev-odd-eq-5-1}.

\end{proof}

\subsubsection{Interpolation in the ordinary coefficients}\label{rev-odd-interpolation}

\begin{lemma}[Removal of zero ordinary coefficients]\label{rev-odd-interpolation-result}
At scalar Swan \(m\ge5\), it suffices to establish scalar comparison with every ordinary coefficient nonzero, over all finite residue fields.
\end{lemma}
\begin{proof}

Fix scalar Swan \(m\ge5\) and write \(t=\lfloor m/2\rfloor+1\).
It suffices to prove the comparison, over all finite residue fields,
for ordinary coefficients \(C=\sum_{j=t}^m c_jT^{-j}\) with every
\(c_j\ne0\). 

Indeed use directions of Swan \(m-1\), with ordinary coefficients
\(D_i=a_i\sum_{j=t}^{m-1}T^{-j}\) on \(U^t\); the prescribed linear
characters extend to characters of the unit group. Take \(n=m+1\) directions in
each of two coprime odd constant extensions so large that the classes of
the \(a_i\) modulo the original residue field are linearly independent
over \(\mathbb F_2\). At every nonempty subset each lower ordinary
coefficient becomes nonzero, and the top coefficient stays fixed.
Formula \eqref{rev-odd-eq-5-1} applies because \(h=\max(m,s_\Sigma/4)\) and
\(n(h-m+1)>h\). For the compact calculation put $M=\max(s_\Sigma,4m)$ and
$D=M-4(m-1)$. Write $C_I=C+\sum_{i\in I}D_i$.
Since $v_E(\beta+C)=-M$, the ratios $D_i/(\beta+C)$ have
depth at least $D$. By \eqref{rev-odd-eq-5-2} the alternating
product of the $\beta+C_I$ has relative depth at least $nD>M$.
Thus $\xi_{\rm odd}$ kills it, and its norm is in $U_F^{m+1}$
by the bound $v_F(N(1+y)-1)\ge\lceil v_E(y)/4\rceil$.
For the factors involving $\mu_i$, keep $i\in I$ fixed and
start at $\beta+C+D_i$. The depth is now at least
$(n-1)D>4(m-1)$, sufficient after taking the norm.
This proves cancellation of the field and norm terms in
\eqref{eq:odd-low-scalar} and \eqref{eq:odd-high-scalar}.
In the latter formula the same argument over $F$ applies to $C_I$
with depth one, and \eqref{rev-odd-eq-5-1} applies to the fourth
powers of the rank-one factors. Thus both sides have trivial
$n$-th difference, so equality at all nonempty vertices gives
equality at the empty vertex.

For descent let $d$ be either odd extension degree. With field labels
and scalar character pulled back by norm, the parameter over the
constant extension is the restriction of $\Sigma$ by the argument
of Proposition~\ref{prop:odd-full-determinant}, since $d$ is odd.
For any of the Weil factors at the empty vertex, unramified induction
raises the epsilon factor to its $d$-th power. Indeed the unramified
characters of order dividing $d$ have product one, so the unramified
twist factors cancel, and the induction constant is one by the
same argument for the trivial representation. On the compact side
$C$ is unchanged, the characteristic polynomial commutes with
scalar extension, and each character value on the original field
is raised to the $d$-th power, including the additive value by
trace. Both powers of the original quotient are therefore one.
Coprimality of the two degrees gives the assertion over $k$.

At \((15,7)\) it also suffices to take one scalar character for each
such ordinary coefficient. Two lifts of the same coefficient differ by
a character \(\mu\) of Swan at most three. In the two-factor variation
theorem used in \S\ref{rev-odd-notation} take dominant character \(\chi\) of Swan seven
and virtual factors \(\Sigma-4,\mu-1\). Its strict inequality holds
because \(15/4+3<7\), giving
\[
 \frac{\eps(\Sigma\chi\mu)}{\eps(\chi\mu)^4}
   =\frac{\eps(\Sigma\chi)}{\eps(\chi)^4}.
\]
For the type formula, \(v_E(\beta/C)=28-15=13\), hence
\(N_{E/F}(1+\beta/C)\in U_F^4\) and its \(\mu\)-value is one.
Thus the comparison at this pair reduces to one normalized Weil
value per \((c_7,c_6,c_5,c_4)\in(k^\times)^4\), for every quartic
type; the lower scalar refinements are determined.

The type side simplifies further along the entire adjacent family
\(m=2{j_{\rm d}}+1,\ s_\Sigma=2m+1\). Let \(e_i(\beta)\) denote the elementary
coefficients of the characteristic polynomial of multiplication by
\(\beta\) on \(E/F\), and let \(c_m=[T^{-m}]C\). The Weil
identity to be evaluated in this family is
\begin{equation}\label{rev-odd-eq-6-1}
 \frac{\eps(1/2,\Sigma\chi,\psi_F)\det\Sigma(C)}
      {\eps(1/2,\chi,\psi_F)^4}
  =\Psi\!\left(\frac{\overline{T^m e_2(\beta)}}{c_m}\right).
\end{equation}
Indeed \(v_E(\beta/C)=2m-1\ge(s_\Sigma+1)/2\) for \(m\ge3\).
Thus \(\xi_{\rm odd}(1+\beta/C)\) has the ordinary additive exponent
\(\Tr(\beta^2)/C\), using the trace-residue identity.
Since \(v_F(\Tr\beta)\ge-{j_{\rm d}}\) and the characteristic
is two, this exponent is in \(T\OO_F\).
Also \(N(1+\beta/C)\in U_F^{{j_{\rm d}}+1}\), where \(\chi\) is ordinary.
Its additive exponent is
\[
 C\bigl(N(1+\beta/C)-1\bigr)
 =\Tr\beta+e_2(\beta)/C
           +e_3(\beta)/C^2+N(\beta)/C^3 .
\]
The first term cancels the fixed additive factor of \S\ref{rev-odd-notation}. The third and
fourth terms have valuations at least \({j_{\rm d}}\) and \(2{j_{\rm d}}\), since
\(v_F(e_i(\beta))\ge\lceil-i(2m+1)/4\rceil\). The second is integral,
with residue as in \eqref{rev-odd-eq-6-1}. Finally \(\xi_{\rm odd}(C)=\det\Sigma(C)\).
Only algebraic norms and traces occur in the displayed identities, so they also cover inseparable type fields. The two-factor variation above applies along this family
since \((2m+1)/4+{j_{\rm d}}<m\). Thus all lower scalar refinements are accounted
for once \eqref{rev-odd-eq-6-1} is proved for one lift of each generic ordinary coefficient.

\end{proof}

\section{Scalar twists of the odd Fourier construction}\runningguide{Part \thepart\quad\S\thesection\qquad Scalar twists of the odd Fourier construction}
\label{rev-odd-scalars}

Let $\pi$ and $\Sigma$ be the pair constructed in
Section~\ref{sec:fourier}, and let $\chi$ be a scalar character of Swan
conductor $m$. We prove the Weil-side identities corresponding to the
two Godement--Jacquet formulas \eqref{eq:odd-low-scalar} and
\eqref{eq:odd-high-scalar}. In the scalar Fourier calculations of this section we use
the absolute-trace character \(\Psi_1\). Indeed if
\(\Psi(x)=\Psi_1(\kappa x)\), replace \(\beta,b,C\) by
\(\kappa\beta,\kappa b,\kappa C\) with \(T\) fixed. The ordinary
type character, the inducing Artin--Schreier character and the
Fourier kernel are unchanged under this identification of the
dual coordinates. The determinant identity of
Proposition~\ref{prop:odd-full-determinant} supplies the same
additive-character multiplier on both sides, including after
scalar twist. In particular all Witt and Artin--Schreier
coordinates below use this normalization.
The even values of $m$ admit one uniform calculation. For odd $m$, the general Fourier calculation applies from
$m=7$ onward, with the remaining cases $m=3,5$ treated separately.

\subsection{The uniform comparison for even scalar conductors}\label{rev-odd-even-scalar}

\begin{proposition}[The even scalar comparison]\label{rev-odd-even-scalar-result}
For every even scalar Swan conductor, the Weil factor of the odd quartic parameter agrees with the scalar Godement--Jacquet factor. The same comparison holds for odd scalar Swan \(m\) whenever the quartic Swan is greater than \(4(m+1)\).
\end{proposition}
\begin{proof}

The tame case is Theorem~\ref{thm:odd-tame-covariance}.
Let \(m=2n\), \(n\ge1\). We treat \eqref{eq:odd-low-scalar} and
\eqref{eq:odd-high-scalar} together.
For \(s_\Sigma=1,3\), one has \(m\ge2>s_\Sigma/2\), so
Theorem~\ref{thm:odd-high-scalar-comparison} applies directly.
Assume \(s_\Sigma>4\), and put
\(r=2n-1\), \(e=s_\Sigma-4\), \(\sigma_n=(-1)^{n-1}\).
Lemma~\ref{lem:odd-scalar-tame-variation} and additive covariance
allow \(\chi(T)=1\), \(\chi|_{k^\times}=1\), and the absolute-trace
residue character. Remove unramified absolute-value twists and
work at the central point. Write
\(\theta=\xi_{\mathrm{FT}}\), \(R=\Ind_{W_E}^{W_B}\theta\),
\(W=\mathcal F_\Psi^{(\infty,\infty)}R\), and
\(A_R=\eps_0(R,d(b^{-1}))\). We evaluate the quotient
\(\eps_0(R\otimes H_\chi,d(b^{-1}))/A_R^r\)
in the arithmetic convolution identity \eqref{eq:fourier-convolution-factor}.

Take the canonical ordinary representative
\(C(z)=\sum_{j=n+1}^{2n}c_j z^{-j}\), and set \(b=zC(z)\).
Then \(K=k((z))\) is a totally tame extension of \(B\) of degree
\(r\). With \(Q(y)=\chi^{-1}(1+yT^n)\) and
\(G=q^{-1/2}\sum Q(y)\), the arithmetic Fourier formula is
\begin{equation}\label{rev-odd-eq-10-1}
 H_\chi=\Ind_{W_K}^{W_B}
  \left(\unr_{K}(-\sqrt q\,G^{\sigma_n})\,
        \chi_z\AS_\Psi(C(z))\right).
\end{equation}
This is Lemma~\ref{lem:even-scalar-fourier-input}, including
the arithmetic Frobenius scalar and
\(G^4=(-1)^{[k:\mathbb F_2]}\).

Let \(g=\gcd(r,e)\), \(h=e/g\), \(l=r/g\). The components \(M_i\)
of \(E\otimes_B K\) have tame ramification indices \(h\) over \(K\)
and \(l\) over \(E\), and residue degrees \(f_i\) with \(\sum f_i=g\).
The two component Swans are \(l s_\Sigma\) and \(hm\). Their
ordering changes at \(e=4r\), which is impossible for odd \(e\).
In either range the ordinary coefficient relative to \(db/b\) is
exactly \(F_0=\beta+C(z)\). To see this on a component, for a
unit increment of depth \(j\), the linear term in the tame norm
to a field of ramification index \(d\) has depth at least
\(\lceil j/d\rceil\); the nonlinear terms have depth at least
\(\lceil2j/d\rceil\). At the ordinary cutoff \(j\) of the product,
\(2j\) exceeds both Swans. Thus both norm characters are ordinary
there, with coefficients \(\beta\) and \(b/z\) respectively.
For \(C(z)=b/z\), one has \(C(z)\,dz/z+dC(z)=db/z\).
If \(e>4r\), the ordinary-coefficient estimate just proved also holds for
\(\theta_M\) at the middle depth \(hn\), because \(2hn>l s_\Sigma\).

Each component induction constant at \(d(1/b)\) equals one. Its unramified part has constant one since this differential has even order. For the remaining odd tame part apply Lemma~\ref{lem:odd-tame-constant}, using that the permutation determinant is unramified to change the unit in the differential. 

For \(e<4r\) the larger component Swan is odd, so the ordinary
coefficient gives the Tate phase. For \(e>4r\) it is even.
Represent the entire middle quotient on \(M_i\) by \(y=a z^n\),
\(a\in k_{f_i}\). The linear contribution of \(\theta_M\) cancels
against its additive coefficient. On \(K\) the normalized remaining
function is
\[
 Q(a)\Psi(n c_m a^2)=Q(a)^{-{\sigma_n}}.
\]
Indeed the extra term is \(C(z)\,d\log(1+az^n)\) together with
the linear pairing against \(C(z)db/b\); the chosen \(C\) has
zero \(z^{-n}\)-coefficient. Over the component one must take
this function over its residue field to the \(h\)-th power.
If \(G_f\) is its underlying \(Q\)-Gauss sum over \(k_f\),
then \(G_f=(-1)^{f-1}G^f\) by Frobenius on the one-dimensional
compact cohomology. For odd \(h\) the Gauss sum of \(Q_f^h\) is
\(\delta_{h,k_f}G_f^h\), where
\(\delta_{d,k}=(-1)^{[k:\mathbb F_2](d^2-1)/8}\): this follows
by reducing \(h\) modulo four and using \(G_f^4=(-1)^{[k_f:\mathbb F_2]}\).
The product of the middle factors over the components is
therefore \(\delta_{e,k}G^{-{\sigma_n} e}\).
Here the permutation sign \((-1)^{g-\#\{i\}}\) of the common
residue roots is \(\delta_{g,k}\): Frobenius on their exponents
is multiplication by \(|k|\) followed by translation modulo the
odd integer \(g\). Translation has even sign and the sign of
doubling modulo \(g\) is \((-1)^{(g^2-1)/8}\) (the quadratic
supplement for 2, or the permutation-sign form of Gauss's lemma).
Multiplicativity gives \(\delta_{g,k}\delta_{h,k}=\delta_{e,k}\).

Choose \(b=\lambda u^{-e}\), and let \(J_e(z,v)\) be the
unit of Lemma~\ref{lem:scalar-four-weierstrass-norm}.
The degree-\(r\) polynomial for \(1/z\) and that lemma give
\[
 \begin{aligned}
 N_{M/E}(F_0/\beta)&=(T^m/c_m)(\beta+C(T)),\\
 N_{M/K}(bF_0)&=\lambda^{-4}b^{2e+4}J S,\qquad
 S=N_{E/F}(1+\beta/C(T)),\quad J=J_e(z,\lambda/b).
 \end{aligned}
\]
Indeed \(F_0=\beta+b/z\), and the second equality follows by
multiplying the lemma's norm of \(1+z/T(u)\) by
\(b^{2e}z^{-e}\). These finite-free norm identities retain every
component and inseparable multiplicity. Since \(\lambda/b\)
starts in degree \(m-1\), the first correction in \(J\) has
degree \(m\), and
\[
 \chi_z(J)=\Psi\bigl(\lambda[u^e](1/T(u))\bigr)
         =\psi_F(\Tr_{E/F}\beta).
\]
The equality on the right follows from
\(\beta\,dT/T=db/T-d\beta\). The two Artin--Schreier values
on \(F_0\) cancel by \(\Res_M dF_0=0\);
their values on the additional \(b\) have zero residue from
\(db/z\). The additive \(\beta\)-value cancels its \(r\)
denominator copies in \(A_R^r\).

In the remaining phase calculations put
$E_\chi=\eps_F(1/2,\chi,\psi_F)$, so that the modified constant in
\eqref{eq:fourier-convolution-factor} is $q^{(m-1)/2}E_\chi$.
The scalar Tate formula is
\(E_\chi=G\chi(C(T))^{-1}\), hence \(\chi_z(b)=G/E_\chi\).
Put \(\mathcal S=\max(s_\Sigma,4m)\) and
\(\mathcal N=\max(rs_\Sigma,em)\). In
\eqref{eq:fourier-convolution-factor}, determinant and scalar
modified factors contribute \(q^{2m-er}\); quartic normalization
and conversion to the central logarithmic factor contribute
\(q^{-\mathcal S+2}\); the Fourier weight and conversion of the
remaining quotient contribute
\(q^{(\mathcal N+er)/2+(\mathcal N-rs_\Sigma)/2}\).
Their total exponent is
\(4-er-\mathcal S+\mathcal N=0\).
The phase of the prescribed quartic normalization is
\(\nu_\Sigma=-\delta_{e,k}\), since
\(((s_\Sigma+4)^2-e^2)/8=2s_\Sigma\) is even.

Let \(D\) be the aggregate of \(-v_{M_i}(bF_0)\), with residue
multiplicities. Then \(D=r(2e+4)\) for \(e<4r\), and
\(D=e(2r+1)\) for \(e>4r\). Substitution of the norms and
middle factors into the convolution identity gives exactly
\[
 \begin{aligned}
 \eps_F(1/2,\Sigma\chi,\psi_F)
 ={}&\nu_\Sigma^{\mathcal S}
 \xi_{\mathrm{odd}}(\beta+C(T))^{-1}
 \psi_F(\Tr_{E/F}\beta)\,
 \chi(S)^{-1}E_\chi^4\\
 &\quad\times(-G^{\sigma_n})^D G^{-(2e+4)}
 \begin{cases}1,&e<4r,\\
               \delta_{e,k}G^{-\sigma_ne},&e>4r.
 \end{cases}
 \end{aligned}
\]
For \(e<4r\), \(\mathcal S=4m\), and
\(\nu_\Sigma^{\mathcal S}=1\). Also
\((-G^{\sigma_n})^DG^{-(2e+4)}=1\), because \(D\) is even,
\(\sigma_nr\equiv1\pmod4\), and \(G^8=1\).
This is \eqref{eq:odd-high-scalar}.

For \(e>4r\), replace \(\chi(S)^{-1}E_\chi^4\) by
\(G^4\chi(N_{E/F}(\beta+C(T)))^{-1}\). The remaining Gaussian
product is
\[
 (-G^{\sigma_n})^{e(2r+1)}G^{-(2e+4)}G^4
          \delta_{e,k}G^{-\sigma_ne}=-\delta_{e,k}.
\]
Here \(\mathcal S=s_\Sigma\) is odd, so
\(\nu_\Sigma^{\mathcal S}=-\delta_{e,k}\) cancels it.
This proves \eqref{eq:odd-low-scalar} with its exact arithmetic
phase. The common conductor and determinant restore all spectral
parameters, additive characters and unramified absolute values;
Lemma~\ref{lem:odd-scalar-tame-variation} restores the tame parts.

There is a further consequence for any odd scalar Swan \(m\).
If \(s_\Sigma>4(m+1)\), take directions of the now proved even
Swan \(m+1\), with independent top coefficients after two sufficiently large coprime odd constant extensions. Centre the product at the given Swan-\(m\)
character. The Weil representation has break \(s_\Sigma/4>m+1\),
so \eqref{rev-odd-eq-5-1} applies in sufficiently high degree. The type coefficients
at the other vertices may be taken as \(C+\sum D_i\) on their
ordinary subgroup, since the cutoff for Swan \(m+1\) is no smaller
than that of \(m\). The type product is again one with increments
of depth at least \(s_\Sigma-4(m+1)\). All nonempty comparisons
are the proved even case. Descent gives the comparison at the
original scalar. After this reduction, the remaining odd scalar Swans \(m\)
satisfy \(2m<s_\Sigma<4(m+1)\), with \(s_\Sigma\) odd.
\end{proof}

\subsection{Explicit forms of the even-conductor comparison}
\label{sec:odd-even-explicit-forms}

The three smallest positive even conductors illustrate the two
Gaussian factors in Proposition~\ref{rev-odd-even-scalar-result}.
Write \(G_\chi=G\) and \(e=s_\Sigma-4>0\). In the third column
we divide the unramified scalar of \eqref{rev-odd-eq-10-1} by
\(\sqrt q\). The last column gives the product over all components
when \(e>4r\). When \(e<4r\) there is no middle quotient.
\[
\begin{array}{c c c c c}
 m&r=m-1&\text{Fourier scalar}&4r&\text{Middle factor for }e>4r\\
 \hline
 2&1&-G_\chi&4&\delta_{e,k}G_\chi^{-e}\\
 4&3&-G_\chi^{-1}&12&\delta_{e,k}G_\chi^e\\
 6&5&-G_\chi&20&\delta_{e,k}G_\chi^{-e}
\end{array}
\]
We record the convolution formulas and the cubic calculation used
again at Swan five.

\subsubsection{The quadratic Witt specialization}

\begin{proposition}[Scalar characters of Swan conductor two]
\label{prop:swan-five-scalar-comparison}
Let \(\pi\) arise from specified odd minimal type data of
Definition~\ref{def:odd-Fourier-data}, and let \(\Sigma\) be
its normalized Fourier parameter.  For every quasi-character
\(\chi\) of \(F^\times\) of Swan conductor two, the scalar
local factors of \(\pi\) and \(\Sigma\) agree for every
spectral parameter and every nontrivial additive character.
\end{proposition}
\begin{proof}
We apply Proposition~\ref{rev-odd-even-scalar-result} with \(m=2\).
The Gaussian presentation gives the following identities.
For \(s_\Sigma=1,3\), Theorem~\ref{thm:odd-high-scalar-comparison}
applies directly. Otherwise normalize \(\chi(T)=1\) and
\(\chi|_{k^\times}=1\), and use \(c,\chi^*,g\) from
Lemma~\ref{lem:gaussian-fourier-factor}. Put
\[
\begin{gathered}
 e=e_{\mathrm{FT}}=s_\Sigma-4,\qquad f_{\mathrm{res}}=[k:\mathbb F_2],\\
 \chi_B=\chi^*\circ N_{E/B},\\
 \theta_\chi=\xi_{\mathrm{FT}}\chi_B^{-1},\qquad
 \eps_\chi=\eps_F(1/2,\chi,\psi_F).
\end{gathered}
\]
The two slopes are distinct, so
\(\Sw_E\theta_\chi=\max(s_\Sigma,2e)\).
The exponent of an unramified twist for \(dx_B=d(b^{-1})\) is
\(\Sw_E\theta_\chi+e\).
Substitution in \eqref{eq:gaussian-fourier-factor}, with
\(\det R(c)=\xi_{\mathrm{odd}}(c)\) and the prescribed
quartic normalization, gives
\begin{equation}
\begin{split}
 \eps_F(1/2,\Sigma\chi,\psi_F)
 ={}&\xi_{\mathrm{odd}}(T)^2\xi_{\mathrm{odd}}(c)^{-1}
 \frac{\eps_E(1/2,\theta_\chi,\psi_{E,dx_B})}
      {\eps_E(1/2,\xi_{\mathrm{FT}},\psi_{E,dx_B})}\\
 &{}\cdot
 \begin{cases}
  \eps_\chi^4,&e<4,\\
  (-1)^{f_{\mathrm{res}}(e^2-1)/8}\eps_\chi^e,&e>4.
 \end{cases}
\end{split}
 \label{eq:swan-five-weil-scalar}
\end{equation}
Here \(G_\chi=\eps_\chi\) since \(C=c/T^2\) and \(\chi(C)=1\).
For \(e>4\) the middle factor in the table cancels
\(\delta_{e,k}\eps_\chi^e\) by
Lemma~\ref{lem:quadratic-witt-gauss-parity}. For \(e<4\) the scalar
factor is already \(\eps_\chi^4\). The two field norms are exactly
those of Proposition~\ref{rev-odd-even-scalar-result} with
\(r=1\) and \(z=c/b\).
\end{proof}

\begin{corollary}[Scalar twists of the smallest conductors]
\label{cor:odd-swan-one-scalar-tests}
For the fixed odd minimal type data of Definition~\ref{def:odd-Fourier-data}, the normalized Fourier parameter preserves every scalar local factor whose quasi-character has Swan conductor at most one. If \(s_\Sigma\in\{1,3,5\}\), it preserves every scalar local factor. These statements hold for all spectral parameters and nontrivial additive characters.
\end{corollary}
\begin{proof}
Every quasi-character of Swan conductor at most one is an unramified quasi-character times a tame character times \(\AS_{\Psi,F}(a/T)\), with \(a\in k\): the last characters exhaust the character group of \(U_F^1/U_F^2\) by the perfect residue pairing. Theorem~\ref{thm:odd-tame-covariance}, Proposition~\ref{prop:odd-swan-one-covariance} for \(s_\Sigma\ge5\), and Proposition~\ref{prop:swan-three-scalar-comparison} give all these factors. For \(s_\Sigma=1\), Theorem~\ref{thm:odd-high-scalar-comparison} covers every positive scalar Swan conductor; for \(s_\Sigma=3\), it covers every scalar Swan conductor at least two. For \(s_\Sigma=5\), Proposition~\ref{prop:swan-five-scalar-comparison} supplies scalar Swan two, and Theorem~\ref{thm:odd-high-scalar-comparison} supplies every scalar Swan at least three. Theorem~\ref{thm:odd-fourier-bijection} makes these local-factor equalities independent of the presentation of the minimal type.
\end{proof}

\subsubsection{Cubic induction and its norm formula}

At Swan four the transform has rank three. We retain its local
coordinate calculation because adding a term of degree five changes
the covering but leaves the special fibre unchanged.

\begin{proposition}[The arithmetic cubic Fourier transform]
\label{prop:scalar-four-cubic-induction}
Let \(F=k((T))\) have characteristic two, and let \(\chi\)
have Swan conductor four, with \(\chi(T)=1\) and
\(\chi|_{k^\times}=1\). Its local Fourier transform
\(\mathcal F_\Psi^{(\infty,\infty)}\chi\) is induced from a
one-dimensional arithmetic Weil representation of a totally tamely
ramified cubic extension of \(B\).
\end{proposition}
\begin{proof}
Write \(q=2^f\) and use the canonical residue character \(\Psi\).
The ordinary coefficient of \(\chi\) on \(U_F^3\) is
\[
 C(T)=c_4T^{-4}+c_3T^{-3},\qquad c_4\ne0.
\]
Put
\[
 G_\chi=q^{-1/2}\sum_{a\in k}\chi(1+aT^2)^{-1}.
\]
Let \(F_\chi=k((z))\), and embed \(B=k((b^{-1}))\) in \(F_\chi\) by
\[
 b=c_4z^{-3}+c_3z^{-2}.
\]
Writing \(\chi_{F_\chi}\) for the identical scalar character in the variable
\(z\), Lemma~\ref{lem:even-scalar-fourier-input} with \(n=2\) gives
\begin{equation}
 \mathcal F_\Psi^{(\infty,\infty)}\chi
 \simeq
 \unr_B(-q^{1/2}G_\chi^{-1})
 \Ind_{W_{F_\chi}}^{W_B}
       \bigl(\chi_{F_\chi}\AS_{\Psi,F_\chi}(b/z)\bigr).
 \label{eq:scalar-four-cubic-induction}
\end{equation}
Consequently, if
\(\mathcal B_\chi=\unr_B(q^{-1/2})
             \mathcal F_\Psi^{(\infty,\infty)}\chi\), then
\begin{equation}
 \mathcal B_\chi=\Ind_{W_{F_\chi}}^{W_B}\eta,
 \qquad
 \eta=\unr_{F_\chi}(-G_\chi^{-1})
                    \chi_{F_\chi}\AS_{\Psi,F_\chi}(C(z)).
 \label{eq:scalar-four-full-eta}
\end{equation}

Fix a primitive length-three Witt additive character compatible with
\(\Psi\), and write \(\mathbf e_3\), respectively \(\mathbf e_2\),
for its trace characters on \(W_3(k)\), respectively \(W_2(k)\).
Thus
\[
 \mathbf e_3(0,A,B)=\mathbf e_2(A,B),\qquad
 \mathbf e_2(A,B)^2=\Psi(A).
\]
Artin--Schreier--Witt reduction gives the normalized extension of
\(\chi\) to a rank-one sheaf \(\mathcal L_w\) on the affine
\(x=T^{-1}\)-line with representative
\begin{equation}
 w(x)=(\alpha x,\nu x,\rho x+d x^3),
 \qquad \alpha\in k^\times,\quad \nu,\rho,d\in k.
 \label{eq:scalar-four-witt-representative}
\end{equation}
There is no finite singularity and its arithmetic fiber at zero is
trivial.  The displayed odd pole orders are precisely those allowed
by Swan four.  The assumed uniformizer and residue-unit values remove
the constant Witt and tame factors.

By the zero-cycle formula of Lemma~\ref{lem:rank-one-extension-traces},
\(c_4=\alpha^4\) and \(c_3=d\). Indeed the root of \(x^4+a\) has
multiplicity four, while the sum of the Witt vectors over the roots
of \(x^3+a\) is \((0,0,da)\), since the first two elementary
symmetric functions vanish.

Put \(x_0=z^{-1}\), \(t=x_0^{-1}\), and pull the global Fourier transform
back along
\[
 b(x_0)=\alpha^4x_0^3+d x_0^2.
\]
Divide by \(\mathcal L_w(x_0)\AS_\Psi(b(x_0)x_0)\) and make
the affine change of integration variable \(x=x_0+y/x_0\).
Witt subtraction and addition of the Fourier term \(b(x_0)(x-x_0)\)
in the last coordinate give the following Witt representative:
\[
 \begin{split}
 \bigl(&\alpha t y,\ \alpha^2y+\nu t y,\\
       &\alpha^4y^2+\nu^2y
       +(\alpha^2\nu+d)t y^2+\rho t y
       +\alpha^4t^2y^3+d t^3y^3\bigr).
 \end{split}
\]
It defines a lisse sheaf \(\mathcal P\) on \(\mathbb A^1_{k[[t]]}\).
Its special fiber is the length-two quadratic Witt sheaf
\[
 \mathcal Q(y)=\mathcal L_{\mathbf e_2}
                  (\alpha^2y,\alpha^4y^2+\nu^2y).
\]
The same zero-cycle formula, now for the double root of \(x^2+a\),
gives \(\chi(1+aT^2)=\mathbf e_2(\alpha^2a,\nu^2a)^{-1}\).
Since \(\Psi(A^2)=\Psi(A)\), this is exactly the trace of
\(\mathcal Q\) at \(a\). By Lemmas~\ref{lem:stationary-witt-line}
and~\ref{lem:scalar-four-specialization}, the resulting compact
cohomology line therefore has Frobenius
\(-q^{1/2}G_\chi^{-1}\) and injects into the translated Fourier
representation, as required for \eqref{eq:scalar-four-cubic-induction}.
\end{proof}

\begin{lemma}[Tame base change of the middle Gauss factor]
\label{lem:scalar-four-tame-middle-gauss}
Let \(\mathcal A\) be a finite tame \(F_\chi\)-algebra, and use the
character \(\eta\) of \eqref{eq:scalar-four-full-eta}.
For the trace of \(d\log b\), the product of its normalized middle
Gauss factors after norm pullback is
\[
 \Delta_{\mathcal A/F_\chi}(z)G_\chi^{[\mathcal A:F_\chi]},
\]
where \(\Delta\) is the determinant of the corresponding permutation
representation.
\end{lemma}
\begin{proof}
We use the character \(\eta\) of
\eqref{eq:scalar-four-full-eta}, and put \(D=b/z\).
Let \(\mathcal A=\prod_j K_j\) be a finite tame \(F_\chi\)-algebra
of degree \(n\).  Write \(k_j\) for the residue field of \(K_j\),
\(f_j=[k_j:k]\), \(r_j=e(K_j/F_\chi)\), and \(q_j=q^{f_j}\).
We use the additive character \(\psi_j\) defined by the residue trace
and the differential \(d\log b\).  Choose \(w_j\) with
\(z=\kappa_jw_j^{r_j}\), \(\kappa_j\in k_j^\times\).
The asserted product is explicitly
\begin{equation}
 \begin{split}
 &\prod_j q_j^{-1/2}\sum_{a\in k_j}
  (\eta\circ N_{K_j/F_\chi})(1+a w_j^{2r_j})^{-1}
                        \psi_j(Da w_j^{2r_j})\\
 &\hspace{35mm}=\Delta_{\mathcal A/F_\chi}(z)G_\chi^n.
 \end{split}
 \label{eq:scalar-four-tame-middle-gauss}
\end{equation}
Here \(\Delta_{\mathcal A/F_\chi}\) is the determinant of the
permutation representation of the finite \(F_\chi\)-algebra.
Every \(r_j\) is odd.

Write
\(a w_j^{2r_j}=a\kappa_j^{-2}z^2\) and absorb
\(\kappa_j^{-2}\) into the summation variable.  This element belongs
to the maximal unramified subextension \(k_j((z))\), so its tame
norm is its \(r_j\)-th power.  The Artin--Schreier factor of \(\eta\)
is trivial on this square principal unit; its unramified factor is
trivial on units.  Also
\[
 D\,d\log b=c_4z^{-4}\,d\log z
\]
makes the additive factor in the sum equal to one.  Thus the
\(j\)-th factor is
\[
 M_j=q_j^{-1/2}\sum_{a\in k_j}
                    \chi_{k_j}(1+az^2)^{-r_j},
\]
where \(\chi_{k_j}\) is unramified base change of \(\chi\).
Put
\[
 G_j=q_j^{-1/2}\sum_{a\in k_j}\chi_{k_j}(1+az^2)^{-1}.
\]
The quadratic Witt sheaf in the proof of
Proposition~\ref{prop:scalar-four-cubic-induction} has
one-dimensional compact cohomology with Frobenius
\(-q^{1/2}G_\chi^{-1}\).  After the residue extension, its Frobenius
is the \(f_j\)-th power.  The trace formula and conjugation therefore
give the exact extension law
\[
 G_j=(-1)^{f_j-1}G_\chi^{f_j}.
\]
This includes even residue degrees.

The middle character has order dividing four.  Hence \(M_j=G_j\)
or \(G_j^{-1}\), according as \(r_j\equiv1\) or \(3\pmod4\).
Using \(G_j^4=(-1)^{ff_j}\), both cases are
\[
 M_j=\delta_{r_j}(q_j)G_j^{r_j},\qquad
 \delta_{r_j}(q_j)=(-1)^{ff_j(r_j^2-1)/8}.
\]
The determinant of the component permutation representation at \(z\)
is
\[
 \Delta_{K_j/F_\chi}(z)
       =(-1)^{f_j-1}\delta_{r_j}(q_j).
\]
Indeed the cyclic permutation of the \(f_j\) unramified blocks has
sign \((-1)^{r_j(f_j-1)}=(-1)^{f_j-1}\), and the internal tame
permutation has sign \(\delta_{r_j}(q_j)\).  Multiplication over
the components proves \eqref{eq:scalar-four-tame-middle-gauss}.
\end{proof}

\begin{proposition}[Scalar Swan four at odd quartic Swan]
\label{prop:odd-scalar-four-comparison}
Let \(\pi,\Sigma\) be associated with fixed odd minimal quartic
type data.  For every quasi-character \(\chi\) of Swan conductor
four, every spectral parameter, and every nontrivial additive
character, the scalar local factors of \(\pi\) and \(\Sigma\) agree.
\end{proposition}
\begin{proof}
Apply Proposition~\ref{rev-odd-even-scalar-result} with \(m=4\).
For clarity, the cubic polynomial gives
\[
 N_{\mathcal A/E}(1+T/z)
  =1+(c_3/c_4)T+(b/c_4)T^3=(T^4/c_4)(\beta+C(T)),
 \qquad \mathcal A=E\otimes_B F_\chi .
\]
The second norm is the one in that proposition with \(r=3\).
For \(e>12\), Lemma~\ref{lem:scalar-four-tame-middle-gauss}
gives the middle factor \(\delta_{e,k}G_\chi^e\). Indeed
\(N_{F_\chi/B}(z)=c_4/b\), so the permutation determinant
at \(z\) equals \(\delta_{e,k}\). For \(e<12\) the larger
component Swan is odd.
\end{proof}

\subsubsection{Tame quintic Fourier induction}

\begin{lemma}[The arithmetic quintic inducing character]
\label{lem:scalar-six-quintic-fourier}
Let \(\chi\) be a scalar character of Swan conductor six,
normalized by \(\chi(T)=1\) and \(\chi|_{k^\times}=1\).
Its local Fourier transform is induced from an arithmetic
character of Swan conductor six of a totally tamely ramified
quintic extension of \(B\).
\end{lemma}
\begin{proof}
Put
\[
 C=c_6T^{-6}+c_5T^{-5}+c_4T^{-4},\quad c_6\ne0,\qquad
 \zeta_\chi=\chi(C),\qquad
 G_\chi=q^{-1/2}\sum_{a\in k}\chi(1+aT^3)^{-1}.
\]
Write \(\chi_{F_\chi}\) for the character obtained by replacing \(T\) with \(z\).
Let \(F_\chi=k((z))/B\) be the tame quintic extension
\[
 b=c_6z^{-5}+c_5z^{-4}+c_4z^{-3}.
\]
The arithmetic local Fourier transform is
\[
 H_\chi=\unr_B(-\sqrt q\,G_\chi)\,
       \Ind_{W_{F_\chi}}^{W_B}
             \bigl(\chi_{F_\chi}\AS_\Psi(C(z))\bigr).
\]
Consequently its weight-normalized inducing character is
\[
 \eta=\unr_{F_\chi}(-G_\chi)\,
                  \chi_{F_\chi}\AS_\Psi(C(z)),\qquad
 \eps_\chi=\zeta_\chi^{-1}G_\chi,\qquad G_\chi^4=\delta_5=(-1)^{[k:\mathbb F_2]}.
\]
The character \(\eta\) has Swan six and ordinary coefficient \(D=b/z\)
relative to \(d\log b\).
Indeed, \eqref{rev-odd-eq-10-1} with \(n=3\) gives the displayed
induction. Its unramified factor descends to \(B\) since the residue
degree is one. The differential
\[
 D\,d\log b=(c_6z^{-6}+c_4z^{-4})\,d\log z
\]
has nonzero leading coefficient, and the assertion about \(G_\chi\)
follows from Lemma~\ref{lem:stationary-witt-line}.
\end{proof}

\begin{proposition}[Scalar Swan six at odd quartic Swan]
\label{prop:odd-scalar-six-comparison}
For odd minimal quartic type data, every scalar test of Swan six
has matching local factors on \(\pi\) and \(\Sigma\), for all
spectral parameters and nontrivial additive characters.
\end{proposition}
\begin{proof}
We specialize Proposition~\ref{rev-odd-even-scalar-result} to \(m=6\). For \(s_\Sigma=1,3\), use
Theorem~\ref{thm:odd-high-scalar-comparison}. Otherwise put
\(s_\Sigma=e+4\), \(e>0\) odd, and use the normalized scalar,
\(F_\chi,\eta,C,G_\chi,\zeta_\chi,\eps_\chi\) of
Lemma~\ref{lem:scalar-six-quintic-fourier}. Set
\[
 b=\lambda u^{-e},\quad\beta=b/T,\quad D=b/z,\quad
 \mathcal A=E\otimes_BF_\chi=\prod_jK_j,
\]
\[
 d_j=e(K_j/E),\quad r_j=e(K_j/F_\chi),\quad f_j=[k_j:k],\quad
 ed_j=5r_j,\quad\sum_jd_jf_j=5,\quad\sum_jr_jf_j=e.
\]
For the residue trace of \(d\log b\), write
\[
 \Theta_j=(\xi_{\mathrm{FT}}\circ N_{K_j/E})
                    (\eta\circ N_{K_j/F_\chi}),\qquad
 \mathcal E_\chi=
 \frac{\prod_j\eps_{K_j}(1/2,\Theta_j,\psi_j)}
      {\eps_E(1/2,\xi_{\mathrm{FT}},\psi_E)^5},\qquad
 \delta_d=(-1)^{[k:\mathbb F_2](d^2-1)/8}.
\]
In \eqref{eq:fourier-convolution-factor}, all positive powers of
\(q\) cancel by
\(\max(5s_\Sigma,6e)=5e+\max(s_\Sigma,24)-4\).
The component induction constants for \(dx_B\) are one, and
\(\eta(b^{-1})=-\delta_5\eps_\chi\). Consequently
\begin{equation}
 \eps_F(1/2,\Sigma\chi,\psi_F)
 =k_e\,\xi_{\mathrm{odd}}(T)^6\xi_{\mathrm{odd}}(c_6)^{-1}
                          \eps_\chi^{-e}\mathcal E_\chi,
 \qquad
 k_e=\begin{cases}-\delta_5,&e<20,\\
                  \delta_5\delta_e,&e>20.
      \end{cases}
 \label{eq:scalar-six-convolution}
\end{equation}

The quintic polynomial gives
\[
 N_{\mathcal A/E}(1+T/z)
 =1+(c_5/c_6)T+(c_4/c_6)T^2+(b/c_6)T^5
 =(T^6/c_6)(\beta+C).
\]
The second norm and the field characters are those of
Proposition~\ref{rev-odd-even-scalar-result} with \(r=5\).
In particular, for \(e>20\) the middle factor in the table
combines with the inverse unramified factor \(G_\chi^{6e}\)
and the Gaussian in \eqref{eq:scalar-six-convolution} to give
\(\delta_5G_\chi^{6e-e-e}=1\), since \(e\) is odd.
For \(e<20\) the inverse unramified value
\(-\delta_5G_\chi^{s_\Sigma}\) cancels the sign and leaves
\(G_\chi^4\) after the scalar contribution.
\end{proof}

\subsection{The small odd-conductor inputs}
\label{sec:odd-small-odd-inputs}

The general wild Fourier calculation in
Proposition~\ref{rev-odd-wild-fourier-result} starts at scalar Swan
conductor seven.  The conductors three and five require the arithmetic
inputs proved in this subsection.

\subsubsection{The cubic Fourier kernel at scalar Swan conductor three}

\begin{lemma}[The determinant of a rank-two Fourier transform]
\label{lem:airy-full-determinant}
Let \(F=k((T))\) have characteristic two, and let \(\chi\) be
a quasi-character of \(F^\times\) of Swan conductor three,
trivial on \(k^\times\), with \(\chi(T)=1\).
Write its ordinary coefficient on \(U_F^2\) as
\[
 C=c_3T^{-3}+c_2T^{-2},\qquad c_3\in k^\times,\quad c_2\in k,
\]
and put \(\eps_\chi=\eps_F(1/2,\chi,\psi_F)\).
For \(B=k((x_B))\), \(x_B=b^{-1}\), the normalized Fourier
transform
\[
 \mathcal A_\chi=\unr_B(q^{-1/2})
                   \mathcal F_\Psi^{(\infty,\infty)}\chi
\]
is an irreducible rank-two Weil representation of pure
slope \(3/2\), and its determinant is
\begin{equation}
 \det\mathcal A_\chi
   =\unr_B(\eps_\chi)\,
        \AS_{\Psi,B}\bigl((c_2/c_3)b\bigr).
 \label{eq:airy-full-determinant}
\end{equation}
\end{lemma}
\begin{proof}
The rank, slope and irreducibility follow from the local
Fourier equivalence.  Set \(z_0=c_2/c_3\).
The rank-one Gauss integral has even Artin conductor four
and no middle quotient.  Since \(\chi(c_3)=\chi(T)=1\)
and \(\psi_F(C)=1\), it gives
\[
 \eps_\chi=\chi(C)^{-1}
               =\chi(1+z_0T)^{-1}.
\]
Let \(\mathcal C\) be the rigidified Witt sheaf of \(\chi\) on the
\(y=T^{-1}\) line. Put \(\mathcal P_b=\mathcal C(y)\AS_\Psi(by)\).
At the geometric generic point over \(B\) the Fourier complex of
\(\mathcal C[1]\) is
\[
 R\Gamma_c(\mathbb A^1_{\bar B},\mathcal P_b)[2].
\]
One shift comes from the input and one from the Fourier functor.
The coefficient is lisse on the affine line and has Swan three at
infinity, since the linear twist has Swan one. Thus \(H_c^0,H_c^2\)
vanish and \(H_c^1\) has dimension two by the Euler characteristic
formula. By stationary phase
\cite[(2.3.3.1)(iii), (2.4.2.1)(iii), (2.4.2.2) and (2.4.2.3)]{Laumon}
there are no finite singularities contributing to the dual infinity
germ. Its degree \(-1\) is the arithmetic representation
\[
 H_c^1(\mathbb A^1_{\bar B},\mathcal P_b)
     \simeq\mathcal F_\Psi^{(\infty,\infty)}\chi .
\]
The reciprocal-polynomial formula of
Lemma~\ref{lem:rank-one-extension-traces} realizes \(\mathcal C\)
by the linear units \(1+yT\) with the inverse character. Since
\[
 \frac{(1+yT)(1+zT)}{1+(y+z)T}
    \equiv 1+yzT^2+yz(y+z)T^3\pmod{T^4},
\]
the ordinary law gives the arithmetic polarization below.
Indeed over each residue extension the norm on \(U^2/U^4\)
is coefficientwise trace, since the products of two increments
vanish there. The trace argument in the proof of
Lemma~\ref{lem:quadratic-witt-fourier} applies on the entire
\((y,z)\)-plane, including the axes by rigidification. Thus
\[
 \mathcal C(y+z)
 \simeq\mathcal C(y)\mathcal C(z)\,
       \AS_\Psi\bigl(c_3(y^2z+yz^2)+c_2yz\bigr).
\]
Taking \(z=y\) yields \(\mathcal C(y)^2=\AS_\Psi(c_2y^2)\).
Since \(c_3z_0=c_2\), we obtain an arithmetic identification
\[
 \mathcal C(y)\mathcal C(y+z_0)\simeq\mathcal C(z_0).
\]
It is symmetric for \(z_0=0\). For \(z_0\ne0\), descend the product
by interchanging the factors along the étale double cover
\(w=y^2+z_0y\). After division by \(\mathcal C(z_0)\) the descended
line is trivial on the cover, so its character factors through the
group of order two. Choose \(w\in k\) outside the image of
\(y\mapsto y^2+z_0y\) on \(k\), which has kernel of order two.
Frobenius interchanges the roots, so its value on the descended
product is the Frobenius value of \(\mathcal C\) at the degree-two
point. By Lemma~\ref{lem:rank-one-extension-traces} it is
\[
 \chi(1+z_0T+wT^2)^{-1}
  =\chi(1+z_0T)^{-1}\Psi((c_2+c_3z_0)w)
  =\mathcal C(z_0).
\]
This tests the nonidentity deck element, proving symmetry.

After tensoring with \(\AS_\Psi(by)\), the coefficient pairing
takes values in the pullback from \(\operatorname{Spec} B\) of
\(\unr_B(\mathcal C(z_0))\otimes\AS_{\Psi,B}(bz_0)\).
This line is constant in \(y\), but can be wild in \(b\).
Compact and ordinary cohomology agree since the wild inertia
invariants at infinity vanish. Pair the first class with the
translate of the second by \(z_0\) and take the compact trace.
Translation preserves the trace and is an involution, so symmetry
on coefficients and graded commutativity give an alternating
pairing. By duality it is perfect. Taking the exterior square
therefore gives the full \(W_B\)-determinant before normalization
\[
 \unr_B(q\,\mathcal C(z_0))\otimes\AS_{\Psi,B}(bz_0),
\]
where the factor \(q\) comes from \(H_c^2(\mathbb A^1_{\bar B},
\overline{\mathbf Q}_\ell)\).
Rank-one reciprocity applied to \((y+z_0)/y\) identifies
\(\mathcal C(z_0)=\chi(1+z_0T)^{-1}=\eps_\chi\).
The normalization by \(\unr_B(q^{-1/2})\)
divides the determinant by \(q\), proving
\eqref{eq:airy-full-determinant}.
\end{proof}

\begin{lemma}[Quadratic induction of the cubic Fourier transform]
\label{lem:cubic-fourier-quadratic-induction}
Let \(\chi\) and \(\mathcal A_\chi\) be as in
Lemma~\ref{lem:airy-full-determinant}, with the canonical
residue character
\(\Psi(x)=(-1)^{\Tr_{k/\mathbb F_2}(x)}\).
After an unramified extension of degree one or three,
\(\mathcal A_\chi\) is induced from a quasi-character of a totally ramified quadratic extension of \(B\).
The induction is an equality of arithmetic representations,
including the Frobenius action.
\end{lemma}
\begin{proof}
Retain \(c_3,c_2,\mathcal C\) and the polarization from
Lemma~\ref{lem:airy-full-determinant}.
The nonzero roots of
\[
 c_3^2d^4+c_2^2d^2+c_3d=0
\]
form the three nonzero elements of a two-dimensional
\(\mathbb F_2\)-space.  Frobenius either fixes a nonzero
root or does so after an unramified cubic extension.
Choose such a root \(d\), writing \(k,q\) for the resulting
residue field and its cardinality. Put \(c=c_3d^3\).
Then \(c_2d^2=c+\sqrt c\).
Choose the canonical length-two Witt character
\(\vartheta\), with central restriction \(\Psi\), and set
\(\mathcal D(u)=\mathcal L_\vartheta(\sqrt c\,u,0)\).
Witt subtraction gives
\[
 \mathcal D(x^2+x)
 =\mathcal L_\vartheta\bigl(
       (\sqrt c+c^{1/4})x,\;cx^3+c^{3/8}x\bigr).
\]
Indeed, subtract
\((\Fr_2-1)(c^{1/4}x,0)\);
the second component becomes \(cx^3+c^{3/4}x^2\),
whose quadratic term reduces to \(c^{3/8}x\).
To determine the possible linear refinement, divide \(\mathcal C(y)\)
by \(\mathcal L_\vartheta(\sqrt{c_2}\,y,0)\AS_\Psi(c_3y^3)\).
The square is trivial by Lemma~\ref{lem:airy-full-determinant},
and the polarization is trivial since the Witt addition term
is \(c_2yz\) and the cubic contributes \(c_3(y^2z+yz^2)\).
Write the quotient as an Artin--Schreier line with reduced
polynomial \(P(y)\) of odd powers, using the trivial fibre at zero.
For odd \(i>1\) the coefficient of \(yz^{i-1}\) in
\(P(y+z)-P(y)-P(z)\) is the coefficient of \(y^i\).
No mixed monomial of this difference has both exponents even.
A nonzero polynomial of this form cannot be \(H^2-H\), by
its highest degree. Hence \(P(y)=ay\) for some \(a\in k\).
Thus
\[
 \mathcal C(y)=
 \mathcal L_\vartheta(\sqrt{c_2}\,y,0)
                  \AS_\Psi(c_3y^3+ay),
\]
and substitution gives
\[
 \mathcal C(dx)=\mathcal D(x^2+x)\AS_\Psi(\alpha x),
 \qquad \alpha=c^{3/8}+ad.
\]

In the Fourier integral put \(y=dx\) and adjoin
\(v\) with \(v^2+v=db+\alpha\).
The kernel becomes
\[
 \mathcal D(x^2+x)\AS_\Psi((v^2+v)x)
   \simeq\mathcal D(x^2+x)\AS_\Psi(v^2(x^2+x)).
\]
Indeed the two additive parameters differ by \((vx)^2+vx\).
The pushforward of the constant sheaf by \(u=x^2+x\)
is \(\mathbf1\oplus\AS_\Psi(u)\). Thus over \(B'=k((v^{-1}))\)
we take degree-one compact cohomology of
\(\mathcal D(u)\AS_\Psi(tu)\) for \(t=v^2,v^2+1\).
The translation in Lemma~\ref{lem:quadratic-witt-fourier} is
\[
 \mathcal D(u)\AS_\Psi(tu)
      \simeq\mathcal D(u+t/c)\mathcal D(t/c)^{-1}.
\]
Hence the two summands have equal dimension, each one by the rank
calculation in Lemma~\ref{lem:airy-full-determinant}. Since
\(\mathcal D^2=\AS_\Psi(cu^2)\) is geometrically nontrivial,
only \(H_c^1\) contributes to the trace formula for \(\mathcal D\).
The geometric Frobenius eigenvalue there is
\(g_{\mathcal D}=-\sum_{u\in k}\mathcal D(u)\).
The two arithmetic lines before normalization are therefore
\[
 g_{\mathcal D}\mathcal D(v^2/c)^{-1},
 \qquad
 g_{\mathcal D}\mathcal D((v^2+1)/c)^{-1},
\]
where the quotient of the second by the first is
\(\mathcal D(1/c)^{-1}\AS_\Psi(v^2/c)\).
Its wild part is \(\AS_\Psi(v/\sqrt c)\) of Swan one.
The lines are distinct and exchanged by \(v\mapsto v+1\).
Frobenius reciprocity and irreducibility in rank two now give
\begin{equation*}
 \mathcal A_\chi
 =\Ind_{W_{B'}}^{W_B}
   \left(
      \unr(q^{-1/2}g_{\mathcal D})
                     \mathcal D(v^2/c)^{-1}
   \right),
 \qquad v^2+v=db+\alpha.
\end{equation*}
All substitutions and both Gaussian lines are arithmetic,
so the equality includes their Frobenius values.
\end{proof}

\begin{lemma}[The characteristic element of the cubic restriction]
\label{lem:airy-characteristic-element}
Let \(\mathcal A_\chi\) be the rank-two representation of
Lemma~\ref{lem:airy-full-determinant}, and let \(E/B\) be
a totally ramified tame cubic extension.  Set
\[
 \psi_B(v)=\Psi\Res_B(v\,dx_B/x_B),\qquad
 \psi_E=\psi_B\circ\Tr_{E/B},\qquad
 \mathcal A_{\chi,E}=\mathcal A_\chi|_{W_E}.
\]
For these logarithmic additive characters,
the characteristic elements of \cite{DeligneHenniart} satisfy
\[
 \gamma_B(\mathcal A_\chi,\psi_B)
       =c_3b^{-3}\pmod{U_B^1},\qquad
 \gamma_E(\mathcal A_{\chi,E},\psi_E)
       =c_3b^{-3}\pmod{U_E^3}.
\]
The representation
\(\tau_A=\rec_{2,E}^{-1}(\mathcal A_{\chi,E})\)
is minimal of Swan conductor nine.
If \(E_A/E\) and \(\beta_A\) are a quadratic parameter
field and a minimal defining parameter of its type, then
\begin{equation}
 v_E(\Tr_{E_A/E}\beta_A)\ge-3,\qquad
 N_{E_A/E}(\beta_A)\equiv b^3/c_3
                       \pmod{\pp_E^{-6}}.
 \label{eq:airy-type-invariants}
\end{equation}
\end{lemma}
\begin{proof}
We compute both classes by local norm and trace pairings.
Let $M=B$ or $E$, and $r=[M:B]=1$ or $3$. Write
$A_M=\mathcal A_\chi|_{W_M}$ and use $d\log b=d\log x_B$,
also after pullback. The single slope is $3r/2$ by tame
restriction. A rank-one constituent would have nonintegral
Swan conductor, so $A_M$ is irreducible. Integral scalar
breaks cannot cancel its slope. Hence the corresponding
quadratic supercuspidal is minimal of Swan conductor $3r$.
Write $P/M,\beta_P$ for its type field and coefficient.
Thus $v_P(\beta_P)=-3r$, with ordinary subgroup
$U_P^{(3r+1)/2}$.

The determinant in \eqref{eq:airy-full-determinant} has
Swan at most $r$ over $M$. On $U_M^{r+1}$ the ordinary type
formula therefore gives
\[
 v_M(\Tr_{P/M}\beta_P)\ge-r.
\]
Here the logarithmic character has conductor ideal $\pp_M$.

Put $a=(3r+1)/2$ and let $\frP$ be the radical of the
period-two order. For $Y\in\frP^a$ one has
$\tr Y\in\pp_M^{\lceil a/2\rceil}$ and
$\det Y\in\pp_M^a$. Since $\lceil a/2\rceil=r$ in both
cases, any character $\mu$ trivial on $U_M^r$ is trivial on
the determinants of $1+\frP^a$. Thus the ordinary test is
unchanged by twisting. Its Fourier support is
$\beta_P+\frP^{1-a}=\beta_P(1+\frP^a)$.
Rank-two standard compatibility and the one-coset
Godement--Jacquet computation as in Lemma~\ref{lem:odd-scalar-gj}
give
\[
 \frac{\eps_M(1/2,A_M\mu,\psi_M)}
      {\eps_M(1/2,A_M,\psi_M)}
 =\mu(N_{P/M}\beta_P)^{-1}.
\]
This uses only the multiplication determinant, also for
inseparable $P/M$.

Write $\gamma_M=\gamma_M(A_M,\psi_M)$. The strict bound
$r-1<3r/4$ permits \cite[Theorem~4.6]{DeligneHenniart}
with the virtual test $\mu-1$. Thus the same ratio is
$\mu(\gamma_M)$, giving $\gamma_M N_{P/M}\beta_P\in U_M^r$.
To evaluate $\gamma_M$, take the constant extension $M'/M$
of degree one or three in
Lemma~\ref{lem:cubic-fourier-quadratic-induction} and put
$\psi_{M'}=\psi_M\circ\Tr_{M'/M}$. For every character
$\eta$ trivial on $U_{M'}^r$ use the virtual test
$W=\Ind_{W_{M'}}^{W_M}(\eta-1)$. It has rank zero and
breaks at most $r-1$, since the extension is unramified.
Its determinant is $\eta|_{M^\times}$ by transfer, the
permutation determinants cancelling. The same theorem,
the projection formula and induction in dimension zero give
\[
 \eta(\gamma_M)
 =\frac{\eps_{M'}(1/2,(A_M|_{W_{M'}})\eta,\psi_{M'})}
        {\eps_{M'}(1/2,A_M|_{W_{M'}},\psi_{M'})}.
\]
In particular one can test every residue character upstairs
without taking a cube root or transferring a type.

Write $k'$ for the new constants and use the notation of the
quadratic induction lemma:
\[
 D=M'(v),\qquad v^2+v=d_* b+\alpha,\qquad
 c=c_3d_*^3,\qquad A=c^{-1/4}.
\]
This Artin--Schreier extension has break $r$ and different
exponent $r+1$, since $d_* b+\alpha$ has odd pole order $r$
(here $d_*$ is the chosen nonzero constant).
The restriction to $M'$ is induced from the line on $D$
in that lemma, by disjointness of the quadratic and odd tame
extensions. Up to its unramified factor the line is the inverse
Witt character of $(Av,0)$, since $(Av)^2=v^2/\sqrt c$
and Witt Frobenius preserves the character.

In $D$ one has $v_D(v)=-r$, so $D/k'((1/v))$ is totally
tamely ramified of degree $r$. On the latter base the line
has Swan two and ordinary differential $A^2v^2\,d\log v$,
since on $1+a/v^2$ the double root in
Lemma~\ref{lem:rank-one-extension-traces} gives the Witt sum
$2(A\sqrt a,0)=(0,A^2a)$. Inversion has no effect on this
last additive digit. On $U_D^{r+1}$ the
linear term of the tame norm has depth at least two and
each higher term has depth at least three in the base.
Thus the pulled-back line has Swan $2r$ and the same
ordinary differential pulled back to $D$. Relative to
$d\log b$ its coefficient is
\[
 C=A^2v(v^2+v+\alpha),\qquad
 C\,d\log b=A^2v\,dv .
\]

For $y\in\pp_D^r$, both $\Tr_{D/M'}y$ and $N_{D/M'}y$ lie
in $\pp_{M'}^r$: the trace bound is
$\lfloor(r+r+1)/2\rfloor=r$ by the different.
Thus $\eta\circ N_{D/M'}$ is trivial on $U_D^r$.
Averaging the Tate integral over $U_D^{r+1}$ restricts it
to $C U_D^r$, since the Swan conductor is $2r$.
The entire middle sum is common. The induction constant
also cancels, so the quotient is $\eta(N_{D/M'}C)^{-1}$.
But
\[
 N_{D/M'}C=c^{-1}(d_* b+\alpha)(d_* b)^2
          \equiv b^3/c_3\pmod{(b^3/c_3)\pp_{M'}^r}.
\]
Thus $\gamma_M\in(c_3b^{-3})U_{M'}^r$ by character
separation. Intersecting with $M^\times$ gives the asserted
class over $M$ and hence
$N_{P/M}\beta_P\in(b^3/c_3)U_M^r$. For $r=3$ this gives
the precision $\pp_E^{-6}$ in \eqref{eq:airy-type-invariants}.
\end{proof}

\subsubsection{Quartic Swan conductors seven and nine}

\begin{proposition}[All scalar factors at minimal Swan conductor seven]
\label{prop:swan-seven-scalar-comparison}
Let \(F=k((T))\) have characteristic two, and let
\(\pi\) and \(\Sigma\) be the supercuspidal representation
and normalized Fourier parameter associated with fixed
odd minimal type data of
Definition~\ref{def:odd-Fourier-data}, with \(s_\Sigma=7\).
For every quasi-character \(\chi\) of \(F^\times\), every
spectral parameter \(s\), and every nontrivial additive
character \(\psi\) of \(F\),
\[
 L(s,\pi\otimes(\chi\circ\det))
       =L(s,\Sigma\otimes\chi)=1,
\]
\[
 \eps_F(s,\pi\otimes(\chi\circ\det),\psi)
       =\eps_F(s,\Sigma\otimes\chi,\psi).
\]
\end{proposition}
\begin{proof}
Corollary~\ref{cor:odd-swan-one-scalar-tests} covers scalar
Swan conductor at most one,
Proposition~\ref{prop:swan-five-scalar-comparison} covers
Swan conductor two, and
Theorem~\ref{thm:odd-high-scalar-comparison} covers every
scalar Swan conductor at least four.
It remains to prove the comparison at scalar Swan three.
First impose \(\chi(T)=1\) and \(\chi|_{k^\times}=1\),
and use \(C,c_3,c_2,\eps_\chi\) from
Lemma~\ref{lem:airy-full-determinant}; set \(z_0=c_2/c_3\).

For the fixed quartic type, \(b=T\beta\),
\(B=k((b^{-1}))\), and \(E/B\) is tame of degree three.
Keep the inducing quasi-character \(\xi_{\mathrm{FT}}\).
The representation
\(\mathcal A_{\chi,E}=\mathcal A_\chi|_{W_E}\)
has rank two and Swan nine, and its logarithmic additive
character is
\(\psi_E(v)=\Psi\Res_E(v\,dx_B/x_B)\).
One has
\begin{equation}
\begin{split}
 \eps_F(1/2,\Sigma\chi,\psi_F)
 ={}&\xi_{\mathrm{odd}}(T)^3
       \xi_{\mathrm{odd}}(c_3)^{-1}\eps_\chi^{-3}\\
 &{}\times
 \frac{\eps_E(1/2,
          \mathcal A_{\chi,E}\xi_{\mathrm{FT}},\psi_E)}
      {\eps_E(1/2,\xi_{\mathrm{FT}},\psi_E)^2}.
\end{split}
\label{eq:swan-seven-rank-two-reduction}
\end{equation}
Apply \eqref{eq:fourier-convolution-factor} with
\(e_{\mathrm{FT}}=m=3\).
Here \(E_\chi=q\eps_\chi\), and
\(\det W(T)=q^2\xi_{\mathrm{odd}}(T)\).
The corresponding powers \(q^{-6}\) and \(q^6\) cancel.
Also
\(\det R(c_3)=\xi_{\mathrm{FT}}(c_3)
             =\xi_{\mathrm{odd}}(c_3)\).
The dimension-zero induction formula replaces the epsilon
quotient over \(B\) by the corresponding quotient over
\(E\) for differential \(dx_B\); its tame induction
constant cancels.  This differential has order two on
\(E\).  Numerator and denominator have total rank two
and Swan fourteen, so conversion from modified to central
factors introduces no relative power of \(q\).

The quartic unramified normalization contributes \(q^{-6}\),
since the twisted Swan is twelve, and conversion from its
logarithmic modified factor contributes \(q^{-4}\).
Replacing the raw transform \(H_\chi\) by
\(\mathcal A_\chi=\unr_B(q^{-1/2})H_\chi\)
contributes \(q^{10}\) in the opposite direction:
over \(E\), for differential \(dx_B\), its unramified
exponent is \(14+2(2+1)=20\).
These powers cancel.  Finally the quotient for $dx_B$ equals the quotient for
$dx_B/x_B$ multiplied by
\(\det\mathcal A_{\chi,E}(x_B)=\eps_\chi^3\),
by \eqref{eq:airy-full-determinant}.
Combining this with \(E_\chi^{-6}\) gives
\eqref{eq:swan-seven-rank-two-reduction}.

The type formula \eqref{eq:odd-high-scalar} gives
\begin{equation}
 \eps_F(1/2,\pi\otimes(\chi\circ\det),\psi_F)
   =\xi_{\mathrm{odd}}(C)^{-1}\eps_\chi^4
       \Psi\!\left(\frac{\overline{T^3e_2(\beta)}}{c_3}\right),
 \label{eq:swan-seven-type-value}
\end{equation}
where \(e_2(\beta)\) is the second elementary coefficient
of multiplication by \(\beta\) on \(E/F\).
To verify this specialization, put \(u=\beta/C\).
It has \(E\)-valuation five, while the ordinary restriction
of \(\xi_{\mathrm{odd}}\) begins on \(U_E^4\).
Since \(v_F(\Tr_{E/F}\beta)\ge-1\),
\[
 \xi_{\mathrm{odd}}(1+u)
    =\psi_F\bigl((\Tr_{E/F}\beta)^2/C\bigr)=1.
\]
The norm \(N_{E/F}(1+u)\) lies in \(U_F^2\), where
\(\chi\) is ordinary.  Its elementary terms of degrees
three and four have valuation at least four and are
killed.  Consequently
\[
 \chi(N_{E/F}(1+u))
       =\psi_F\bigl(\Tr_{E/F}\beta+e_2(\beta)/C\bigr).
\]
The trace term cancels the additive phase in
\eqref{eq:odd-high-scalar}; the remaining residue is
the one in \eqref{eq:swan-seven-type-value}.

For the rank-two quotient in
\eqref{eq:swan-seven-rank-two-reduction}, use the type of
\(\tau_A=\rec_{2,E}^{-1}(\mathcal A_{\chi,E})\).
We use its parameter \(\beta_A\) and quadratic field \(E_A\)
from Lemma~\ref{lem:airy-characteristic-element}.
The ordinary coefficient of
\(\xi_{\mathrm{FT}}\) for \(\psi_E\) is \(\beta=b/T\),
of \(E\)-valuation \(-7\).
The relative shift \(\beta_A/\beta\) has \(E_A\)-depth
five, exactly the ordinary cutoff.  Its type value is
\[
 \psi_E\bigl((\Tr_{E_A/E}\beta_A)^2/\beta\bigr)=1
\]
by \eqref{eq:airy-type-invariants}.
Also
\[
 N_{E_A/E}(1+\beta_A/\beta)
   =1+\frac{\Tr_{E_A/E}\beta_A}{\beta}
        +\frac{N_{E_A/E}\beta_A}{\beta^2}
       \in U_E^4,
\]
which is the ordinary range of \(\xi_{\mathrm{FT}}\).
Its trace term cancels the additive phase.

Write \(\frP_A\) for the radical of the chain order
of this type.  The rank-two Godement--Jacquet integral
uses a function on \(1+\frP_A^8\).
Its Fourier support is
\((\beta_A+\beta)(1+\frP_A^7)\), where the
original type is ordinary because its cutoff is five.
The remaining quotient
\(\frP_A^7/\frP_A^8\) has dimension two
over \(k\).  Its normalized contribution is the
hyperbolic sum
\[
 q^{-1}\sum_{u,v\in k}\Psi(a uv)=1,\qquad a\in k^\times.
\]
The rank-one factor of \(\xi_{\mathrm{FT}}\) has even
Artin conductor eight and no middle quotient.
Thus the ordinary rank-two integral, with the same
measure normalization as Lemma~\ref{lem:odd-scalar-gj},
gives the exact ratio
\[
 \frac{\eps_E(1/2,
            \mathcal A_{\chi,E}\xi_{\mathrm{FT}},\psi_E)}
      {\eps_E(1/2,\xi_{\mathrm{FT}},\psi_E)^2}
   =\det\mathcal A_{\chi,E}(\beta)^{-1}
        \psi_E\bigl(N_{E_A/E}(\beta_A)/\beta\bigr).
\]
In \eqref{eq:airy-type-invariants}, the error in replacing
\(N_{E_A/E}\beta_A\) by \(b^3/c_3\), after division by
\(\beta\), has valuation at least one and is killed by
\(\psi_E\).  Since \(dx_B/x_B=db/b\) in characteristic
two, the last phase is
\(\Psi\Res_E(bT\,db/c_3)\).

Choose a uniformizer
\(\varpi_E\) such that \(b=\lambda\varpi_E^{-3}\),
\(\lambda\in k^\times\), and write
\[
 T=t_4\varpi_E^4+t_5\varpi_E^5+t_6\varpi_E^6+\cdots .
\]
Then \(\Res_E(bT\,db)=\lambda^2t_6\).
For the characteristic polynomial
\[
 Z^4+a_3(T)Z^3+a_2(T)Z^2+a_1(T)Z+a_0(T)
\]
of multiplication by \(b\) on \(E/F\), write
\[
 a_2(T)=a_{2,-1}T^{-1}+O(1),\quad
 a_1(T)=a_{1,-2}T^{-2}+O(T^{-1}),\quad
 a_0(T)=a_{0,-3}T^{-3}+O(T^{-2}).
\]
Substitute \(Z=\lambda\varpi_E^{-3}\), multiply by
\(T^3\varpi_E^{12}\), and compare degrees twelve,
thirteen and fourteen.  This gives
\[
 a_{0,-3}=\lambda^4t_4^3,\qquad
 a_{1,-2}=\lambda^3t_4t_5,\qquad
 a_{2,-1}=\lambda^2t_6.
\]
The two terms involving \(t_5^2\) cancel in characteristic
two.  Since \(e_2(b)=T^2e_2(\beta)\), we obtain
\[
 \Res_E(bT\,db)=\overline{T^3e_2(\beta)}.
\]
The displayed residue identity remains valid when \(E/F\) is inseparable.

Finally, \eqref{eq:airy-full-determinant} gives
\[
 \det\mathcal A_{\chi,E}(\beta)
     =\eps_\chi^{-7}
          \Psi\Res_E(z_0b\,dT/T).
\]
The same phase is, by the ordinary restriction of the
quartic field quasi-character,
\[
 \xi_{\mathrm{odd}}(1+z_0T)
          =\Psi\Res_E(z_0b\,dT/T).
\]
Substitution into \eqref{eq:swan-seven-rank-two-reduction}
therefore changes its prefactor into
\(\xi_{\mathrm{odd}}(C)^{-1}\eps_\chi^4\), because
\(C=c_3T^{-3}(1+z_0T)\).
The residue calculation identifies the remaining sign
with \eqref{eq:swan-seven-type-value}.
This proves equality of the central factors for the
normalized Swan-three quasi-character.

For an arbitrary Swan-three quasi-character, separate
its tame and unramified parts, denoting their product by
\(\nu\).  Twist the fixed field quasi-character by
\(\nu\circ N_{E/F}\) and apply
Theorem~\ref{thm:odd-tame-covariance}; the normalized
calculation just proved then gives the original scalar
test.  Both twisted representations have Swan
twelve and trivial Euler factor.  The determinant
identity of Proposition~\ref{prop:odd-full-determinant}
extends the equality to every nontrivial additive
character, and the common Swan conductor supplies every
spectral parameter.
\end{proof}

\begin{proposition}[Scalar Swan three at minimal Swan conductor nine]
\label{prop:swan-nine-scalar-three-comparison}
Let \(F=k((T))\) have characteristic two, and let
\(\pi,\Sigma\) be associated with fixed odd minimal
quartic type data of Definition~\ref{def:odd-Fourier-data},
with \(s_\Sigma=9\).
For every quasi-character \(\chi\) of \(F^\times\) of
Swan conductor three, every spectral parameter, and
every nontrivial additive character, the scalar local
factors of \(\pi\) and \(\Sigma\) agree.
\end{proposition}
\begin{proof}
Proposition~\ref{prop:odd-fourier-covariance} permits the
canonical residue character after simultaneous scaling
of \(\beta\) and the Fourier coordinate.
Lemma~\ref{lem:odd-scalar-tame-variation} permits
\(\chi(T)=1\) and \(\chi|_{k^\times}=1\).
We use the quadratic decomposition of
Lemma~\ref{lem:cubic-fourier-quadratic-induction}, first
when its \(d\) belongs to \(k\).
Retain \(\xi_{\mathrm{FT}}\) without changing its
unramified or lower-unit values.

Here \(E/B\) is tame of degree five.
Choose a uniformizer \(u\) with \(b=\lambda u^{-5}\),
\(\lambda\in k^\times\). We use
\(\psi_E(x)=\Psi\Res_E(x\,du/u)\), and put
\[
 b_d=db,\qquad h=b_d+\alpha,\qquad
 E'=E[v]/(v^2+v-h),\qquad \varrho=c^{-1/2}.
\]
Let \(\psi_{E'}=\psi_E\circ\Tr_{E'/E}\).
The quadratic extension \(E'/E\) has break five and
different exponent six.  Its trace additive differential
has order four.
The restriction of \(\mathcal A_\chi\) to \(E\) is
induced from
\[
 \eta=\unr(q^{-1/2}g_{\mathcal D})
                       \mathcal D(v^2/c)^{-1}|_{W_{E'}}.
\]
Its inducing quasi-character has Swan ten, whereas
\(\xi_{\mathrm{FT}}\circ N_{E'/E}\) has Swan thirteen.

For a Laurent series \(f=\sum f_iu^i\), put
\[
 \operatorname{Car}(f)=\sum f_{2i}^{1/2}u^i,\qquad
 A=\operatorname{Car}(\beta),\qquad
 B_1=\operatorname{Car}(\beta h).
\]
Thus \(\psi_E(fa^2)=\psi_E(\operatorname{Car}(f)a)\).
The ordinary coefficient on \(U_{E'}^7\) of
\(\eta(\xi_{\mathrm{FT}}\circ N_{E'/E})\) is
\begin{equation}
 C_{E'}=\beta+\varrho b_d v+B_1+A(1+v).
 \label{eq:swan-nine-tate-coefficient}
\end{equation}
To check the norm pullback, write \(y=a_0+f_0v\) of
\(E'\)-depth at least seven.  Then
\(v_E(a_0)\ge4\), \(v_E(f_0)\ge6\), and
\[
 N(1+y)=1+\Tr y+a_0^2+a_0f_0+f_0^2h.
\]
These corrections lie in the ordinary range \(U_E^5\)
of \(\xi_{\mathrm{FT}}\).  The cross term
\(\beta a_0f_0\) has positive valuation, and
\[
 \psi_E(\beta a_0^2+\beta h f_0^2)
   =\psi_E(Aa_0+B_1f_0)
   =\psi_{E'}((B_1+A(1+v))y).
\]
The quasi-character
\(\mathcal D(v^2/c)^{-1}\) on the \(v\)-line has
Swan two and leading coefficient \(\varrho\).
Its lower terms pull back with Swan at most five.
Since \(dv=d\,db\), its ordinary coefficient for the
trace extension of \(db/b\) is \(\varrho b_d v\).
This proves \eqref{eq:swan-nine-tate-coefficient}.

Set
\[
 U=1+z_0T+bT^2/c_3,\qquad z_0=c_2/c_3.
\]
The even-power decomposition of \(\beta h\), using the
single odd power \(b_d=d\lambda u^{-5}\), gives
\(B_1^2+A^2h=b_d\beta\).
The quadratic norm consequently satisfies the exact
identity
\begin{equation}
\begin{split}
 N_{E'/E}C_{E'}&=\beta^2U+R_{\mathrm{corr}},\\
 R_{\mathrm{corr}}&=\beta A+\varrho b_d(A+B_1)+AB_1+
                       \varrho^2\alpha b_d^2.
\end{split}
\label{eq:swan-nine-tate-norm}
\end{equation}
Indeed \(d(1+\varrho)=z_0\) and
\(\varrho^2d^3=c_3^{-1}\).
Since \(v_E(A)\ge-4\) and \(v_E(B_1)\ge-7\),
\(v_E(R_{\mathrm{corr}})\ge-13\).  Thus
\(N C_{E'}/(\beta^2U)\in U_E^5\).

Put
\[
 \mathfrak g_{\mathcal D}=-q^{-1/2}g_{\mathcal D},
 \qquad
 \Phi=\Res_E\left(\frac{R_{\mathrm{corr}}}{\beta U}\frac{du}{u}\right).
\]
The quadratic induction constant is \(\Psi(\alpha)\):
the quadratic character is \(\AS_\Psi(h)\), its ordinary
coefficient is \(b_d\), and its even-Artin-conductor
rank-one integral gives that value.
The product character over \(E'\) has Swan thirteen,
so its Tate integral has no middle quotient.
Moreover \(v_{E'}(C_{E'})=-18\) and
\(\Tr_{E'/E}C_{E'}=\varrho b_d+A\), whose additive value
is \(\psi_E(\beta)\).  Therefore
\[
\begin{split}
 \frac{\eps_E(1/2,
           \mathcal A_{\chi,E}\xi_{\mathrm{FT}},\psi_E)}
      {\eps_E(1/2,\xi_{\mathrm{FT}},\psi_E)^2}
 ={}&\Psi(\alpha)\mathfrak g_{\mathcal D}^{18}
       \mathcal D(v^2/c)(C_{E'})\\
 &{}\times\xi_{\mathrm{FT}}(U)^{-1}
       \Psi(\Phi)\psi_E(\beta).
\end{split}
\]
Here the ordinary value of
\(\xi_{\mathrm{FT}}(N C_{E'}/(\beta^2U))\) was used
only at depth five.

The convolution formula
\eqref{eq:fourier-convolution-factor} gives
\[
\begin{split}
 \eps_F(1/2,\Sigma\chi,\psi_F)
 ={}&\xi_{\mathrm{odd}}(T)^3
      \xi_{\mathrm{odd}}(c_3)^{-1}\eps_\chi^{-5}\\
 &{}\times
 \frac{\eps_E(1/2,
          \mathcal A_{\chi,E}\xi_{\mathrm{FT}},\psi_E)}
      {\eps_E(1/2,\xi_{\mathrm{FT}},\psi_E)^2}.
\end{split}
\]
The powers of \(q\) are
\(q^{6-10}\), from the determinant and scalar modified
factor, \(q^{-6-4}\), from the quartic normalization and
logarithmic conversion, and \(q^{14}\), from replacing
the raw rank-two transform by \(\mathcal A_\chi\).
The last exponent is half of
\(18+2(4+1)=28\), for differential \(dx_B\) of order
four on \(E\).  They cancel.
Since \(dx_B=b^{-1}du/u\), the character change in the quotient
is \(\det\mathcal A_{\chi,E}(b^{-1})\). The two copies of
\(\xi_{\mathrm{FT}}(b^{-1})\) cancel. By
\eqref{eq:airy-full-determinant} this multiplier is
\(\eps_\chi^5\), since \(v_E(b^{-1})=5\) and
\(\Res_E z_0 b\,d\log(b^{-1})=\Res_E z_0\,db=0\).

On the type side, \eqref{eq:odd-high-scalar} is
\[
\begin{split}
 \eps_F(1/2,\pi\otimes(\chi\circ\det),\psi_F)
 ={}&\xi_{\mathrm{odd}}(T)^3
      \xi_{\mathrm{odd}}(c_3)^{-1}
      \xi_{\mathrm{odd}}(U)^{-1}\eps_\chi^4\\
 &{}\times\chi(N_{E/F}U)^{-1}\psi_E(\beta).
\end{split}
\]
In writing it this way,
\(\chi((1+z_0T)^4)=1\) and
\(\psi_E(\beta)=\psi_F(\Tr_{E/F}\beta)\); the second equality follows
from the residue of \(d\beta\).
Thus the comparison is exactly
\begin{equation}
\begin{split}
 &\Psi(\alpha)\mathfrak g_{\mathcal D}^{18}
       \mathcal D(v^2/c)(C_{E'})\Psi(\Phi)\\
 &\hspace{12mm}=
 \eps_\chi^9\AS_{\Psi,E}(\beta)(U)
                    \chi(N_{E/F}U)^{-1}.
\end{split}
\label{eq:swan-nine-witt-phase}
\end{equation}
All values of \(\xi_{\mathrm{odd}}\) below its ordinary
cutoff have already been matched by the exact norm
\eqref{eq:swan-nine-tate-norm}.

For the remaining Witt phase, write
\[
 \beta=u^{-9}P(u),\quad P(u)=\sum_{i\ge0}p_iu^i,\quad
 p_0\ne0,\quad H=d\lambda,\quad w_i=\sqrt{p_i},
 \quad X=\frac{Hw_1}{p_0}.
\]
Define the first norm coefficients by
\[
 N_{E'/k((v^{-1}))}C_{E'}
   =\text{constant}\cdot v^{18}
          (1+\nu_1v^{-1}+\nu_2v^{-2}+\cdots),
\]
\[
 N_{E/F}U=1+\mu_1T+\mu_2T^2+\mu_3T^3+\cdots .
\]
The tame norm and trace-residue formula give
\[
 \nu_1=1+X+\varrho X^2,\qquad
 Y:=\mu_1/d=\varrho^2X^2,\qquad
 \nu_1^2/c=Y^2+Y+\varrho^2.
\]
Let \(Q_{\mathcal D}(a)=\mathcal D(a)^{-1}\).
The pure-inseparable substitution \(u=v^2/c\) gives
\[
 \mathcal D(v^2/c)(C_{E'})
      =Q_{\mathcal D}(\nu_1^2/c)\Psi(\varrho\nu_2).
\]
The leading constant and uniformizer factors have value
one.  Quadratic polarization gives
\[
 Q_{\mathcal D}(x+y)
   =Q_{\mathcal D}(x)Q_{\mathcal D}(y)\Psi(cxy),
 \quad
 Q_{\mathcal D}(x)^2=\Psi(cx^2),
 \quad
 \mathfrak g_{\mathcal D}^2=Q_{\mathcal D}(\varrho)^{-1}.
\]
For the last identity, compare the normalized Gauss sum
with its conjugate, using
\(Q_{\mathcal D}(x)^{-1}
 =Q_{\mathcal D}(x+\varrho)/Q_{\mathcal D}(\varrho)\).
In particular \(\mathfrak g_{\mathcal D}^8=1\).

Put \(\beta_{\mathrm{ct}}=[u^0]\beta\), \(R=N_{E/F}U\)
and \(Z_1=Y^2+Y\). By reciprocity the value of \(\chi\) on
\(1+\mu_1T\) is the inverse of the trace of \(\mathcal C\) at
\(\mu_1=dY\). Apply Lemma~\ref{lem:cubic-fourier-quadratic-induction}
to this unit and the ordinary law to \(R/(1+\mu_1T)\). This gives
\[
 \chi(R)=Q_{\mathcal D}(Z_1)
       \Psi\bigl(\alpha Y+c_2\mu_2+c_3(\mu_3+\mu_1\mu_2)\bigr).
\]
Since \(\beta+c_3T^{-3}=c_3T^{-3}U+c_2T^{-2}\), the residue
of \(\beta\,d\log U\) is the sum of the residues of
\(c_3T^{-3}dU\) and \((c_2T^{-2}+c_3T^{-3})d\log R\)
over \(E\) and \(F\), respectively, by the logarithmic norm identity.
The first is \(\Res_E(db/T)=\beta_{\mathrm{ct}}\). Thus
\[
 \AS_{\Psi,E}(\beta)(U)=
 \Psi\bigl(\beta_{\mathrm{ct}}+c_2\mu_1^2+
               c_3(\mu_3+\mu_1\mu_2+\mu_1^3)\bigr).
\]
Moreover \(z_0/d=1+\varrho\), so that
\(\eps_\chi=Q_{\mathcal D}(\varrho^2+\varrho)^{-1}
\Psi(\alpha(1+\varrho))\).
In the quotient of the two sides of \eqref{eq:swan-nine-witt-phase}
the quadratic factors multiply to
\[
 \begin{aligned}
 &Q_{\mathcal D}(\varrho)^{-1}Q_{\mathcal D}(\varrho^2+Z_1)
       Q_{\mathcal D}(\varrho^2+\varrho)Q_{\mathcal D}(Z_1)\\
 &\hspace{20mm}=\Psi(\varrho^2+\varrho+Z_1+cZ_1^2).
 \end{aligned}
\]
Here \(\varrho^2+\varrho\) and \(Z_1\) have trace zero, as does
\(cZ_1^2+c_2\mu_1^2=cY^4+\sqrt c\,Y^2\).
Since \(c_3\mu_1^3=cY^3\), the required equality reduces to
\begin{equation}
 \Psi\bigl(\Phi+\beta_{\mathrm{ct}}+\varrho\nu_2+c_2\mu_2
                 +\alpha(\varrho+Y)+cY^3\bigr)=1.
 \label{eq:swan-nine-residue-phase}
\end{equation}

For the residue in \eqref{eq:swan-nine-residue-phase}, put
\[
\begin{split}
 J_5=[u^4]P'/P={}&
 \frac{p_1^5}{p_0^5}+\frac{p_1^3p_2}{p_0^4}
 +\frac{p_1p_2^2+p_1^2p_3}{p_0^3}\\
 &+\frac{p_1p_4+p_2p_3}{p_0^2}+\frac{p_5}{p_0},
\end{split}
\]
\[
 \mathfrak a=w_1+w_3u+w_5u^2,\qquad
 \mathfrak b=\sqrt H\,w_0+\sqrt H\,w_2u+\sqrt H\,w_4u^2
                   +(\sqrt H\,w_6+\sqrt\alpha\,w_1)u^3.
\]
Because \(v_E(R_{\mathrm{corr}}/\beta)\ge-4\), only
\(1+z_0T+bT^2/c_3\) from \(1/U\) contributes, giving
\[
\begin{split}
 \Phi={}&\sqrt{\beta_{\mathrm{ct}}}+X+\alpha Y
       +\varrho H[u^3](\mathfrak b/P)
       +[u^2](\mathfrak a\mathfrak b/P)\\
 &+\frac{\varrho^2H^3w_3}{p_0^2}
       +\frac{\varrho^3H^{9/2}}{p_0^{5/2}}.
\end{split}
\]
With
\(p_2^\flat=p_2+\sqrt H\,w_0\),
\(p_3^\flat=p_3+\sqrt H\,w_2\), and
\(p_4^\flat=p_4+\sqrt H\,w_4\), the tame norm is
\[
\begin{split}
 \nu_2={}&\alpha+X+
 \frac{H(p_5+\sqrt H\,w_6+\sqrt\alpha\,w_1)}{p_0}
 +\frac{Hp_1p_4^\flat}{p_0^2}
 +\frac{\varrho H^3w_3}{p_0^2}
 +\frac{\varrho H^3p_1w_1}{p_0^3}\\
 &+H\left(\frac{p_2^\flat p_3^\flat}{p_0^2}
       +\frac{p_1^2p_3^\flat+p_1(p_2^\flat)^2}{p_0^3}
       +\frac{p_1^3p_2^\flat}{p_0^4}+\frac{p_1^5}{p_0^5}\right)\\
 &+\varrho^2H^4
       \left(\frac{p_2^\flat}{p_0^3}+\frac{p_1^2}{p_0^4}\right).
\end{split}
\]

For a direct verification, put \(x=v^{-1}\) and
\(S=u^5=Hx^2/(1+x+\alpha x^2)\).
Writing \(C_{E'}=u^{-9}P_{E'}\), reduction of \(P_{E'}\)
to \(\sum_{i=0}^4a_iu^i\) gives
\[
\begin{aligned}
 a_0&=p_0+Hw_1x+
          H(p_5+\sqrt H\,w_6+\sqrt\alpha\,w_1)x^2+O(x^3),\\
 a_1&=p_1+Hw_3x+O(x^2),&
 a_2&=p_2^\flat+Hw_5x+O(x^2),\\
 a_3&=p_3^\flat+O(x),&a_4&=H\varrho x^{-1}+p_4^\flat+O(x).
\end{aligned}
\]
The terms of its degree-five norm that contribute are
\[
\begin{split}
 N(P_{E'})={}&a_0^5+
 S(a_0^3a_1a_4+a_0^3a_2a_3+a_0^2a_1^2a_3
       +a_0^2a_1a_2^2+a_0a_1^3a_2+a_1^5)\\
 &+S^2(a_0^2a_2a_4^2+a_0a_1^2a_4^2)+O(x^3).
\end{split}
\]
Multiply by
\(N(u)^{-9}=H^{-9}v^{18}(1+x+\alpha x^2)^9\).
The displayed \(Hw_5x\) in \(a_2\), although of relative
\(E'\)-depth nine before reduction, first contributes at
\(x^3\) in this norm.  Remaining omitted terms have
relative depth at least eleven and tame norm in \(U^3\).
This proves both formulas for \(\nu_1,\nu_2\).

The quartic norm gives
\[
\begin{split}
 c_2\mu_2={}&(1+\varrho)HJ_5+
       (1+\varrho)^2H^2\frac{p_1}{p_0^2}\\
 &+(1+\varrho)\varrho^2H^4
          \left(\frac{p_1^2}{p_0^4}+\frac{p_2}{p_0^3}\right).
\end{split}
\]
Indeed, with \(t=T^2/(c_3(1+z_0T))\), we have
\[
 N_{E/F}U=(1+z_0T)^4N_{E/F}(1+tb)
      \equiv 1+t\Tr_{E/F} b+t^2 e_2(b)\pmod{T^3},
\]
since \(v_E(tb)=3\). The coefficients at \(T^{-1}\) and \(T^0\)
in \(\Tr_{E/F}b\) are \(\Res_E b\,dT=\lambda^2p_1/p_0^2\)
and \(\Res_E b\,dT/T=\lambda J_5\), respectively.
The leading \(T^{-2}\) coefficient of \(e_2(b)\) is
\(\lambda^4(p_1^2/p_0^4+p_2/p_0^3)\).
To obtain it, write \(T=u^4(T_4+T_5u+T_6u^2+\cdots)\),
insert \(b=\lambda u^{-5}\) into its quartic characteristic
polynomial, and compare degrees twenty through twenty-two
after multiplication by \(T^5u^{20}\).
The coefficient is \(\lambda^2T_4T_6\).
The coefficient identity remains valid when \(E/F\) is inseparable.

Substitution gives the exact identity
\[
 \Phi+\beta_{\mathrm{ct}}+\varrho\nu_2+c_2\mu_2
             +\alpha(\varrho+Y)+cY^3=Z^2+Z,
\]
where
\[
 Z=\sqrt{\beta_{\mathrm{ct}}}+\varrho^2X^3+(1+\varrho)X
       +\varrho H^2\left(\frac{p_1}{p_0^2}
                   +\frac{\sqrt{p_2}}{p_0^{3/2}}\right)
       +\sqrt{HJ_5}.
\]
This is checked by expanding \(P^{-1}\) through degree
three; all terms are Laurent monomials in
\(\varrho,\sqrt H,\sqrt\alpha,w_0,\ldots,w_6\), and the
\(\alpha\)-terms cancel.  The canonical residue character
kills \(Z^2+Z\).  This proves
\eqref{eq:swan-nine-residue-phase}, hence the exact central
comparison when \(d\in k\).

If a cubic constant extension was needed, its Fourier
normalization is the cube of the original normalization,
and its Weil epsilon factor is the cube of the original
one by the unramified restriction formula.  The possible
sign is one in odd degree.  The exact type formula also
cubes: multiplicative values are pulled back by
norms, and the scalar Swan-three integral has even Artin
conductor and no middle quotient.
The ratio of the original factors is therefore a cube
root of unity.

To remove the ambiguity, use exact tame covariance to
remove the unramified and tame parts of
\(\xi_{\mathrm{odd}}\).
Fourth power is an automorphism of \(k^\times\), and
\(E/F\) is totally ramified, so the required norm pullback
of a tame quasi-character exists.
Lemma~\ref{lem:odd-scalar-tame-variation} removes its
transferred tame multiple from the scalar test on both
sides.  The remaining field and scalar
quasi-characters have finite two-power order.
Choose \(K_0=\mathbf Q(\zeta_{2^N})\) containing their
values and \(\sqrt q\).
The type factor belongs to \(K_0\) by its exact formula.
For the Weil factor, the rank-two Fourier sheaf has
finite-field traces in \(K_0\), by its literal Fourier
sum.  Pull it back by \(b=\lambda u^{-5}\) and tensor
with the global Witt extension of \(\xi_{\mathrm{FT}}\)
having poles only at zero.  It is lisse on the torus
and extends lisse at infinity.
The two tensor factors at zero have breaks \(e+4\) and
\(3e/2\), with \(e=5\) here. They are distinct for every odd
\(e\), so the tensor is totally wild at zero. On the torus
only \(H_c^1\) occurs. The trace formula over every finite
extension and Newton's identities therefore put its Frobenius
determinant in \(K_0\). The same argument with the fibre traces
at \(b=0\) puts the determinant of the unramified germ at
\(u=\infty\) in \(K_0\). Applying \eqref{eq:loc-line} with
\(du/u\) and zero stalks at both ends isolates the local
factor at zero. To pass to \(d(1/b)\) the multiplier
\(1/b=u^e/\lambda\) uses only determinant values in \(K_0\).
Indeed the rank-two Fourier determinant at \(u=0\) is trivial
on residue units by reciprocity and has uniformizer value
equal to the unramified determinant at the other end.
Here one uses the convolution formula
\eqref{eq:fourier-convolution-factor} before any decomposition
requiring the cubic constants. Its numerator uses induction
of a rank-two representation, so the induction constant
occurs squared and is the value at \(-1\) of the permutation
determinant. For the single induced denominator the exponent
\(m-1=2\) is also even. The remaining rank-one factors are
finite Tate sums in \(K_0\), and the determinant of the raw
quartic is in this field by \eqref{eq:odd-candidate} and
Proposition~\ref{prop:odd-full-determinant}. Since \(K_0\)
contains no nontrivial cube root of unity, the comparison
holds over \(k\).

Undo tame covariance and
Lemma~\ref{lem:odd-scalar-tame-variation}.
Both twists have Swan twelve and trivial Euler factors.
The common Swan conductor and determinant identity
give all spectral and additive parameters.
\end{proof}

\subsubsection{Witt reciprocity at higher quartic Swan conductor}

\begin{proposition}[Scalar twists of Swan conductor three]
\label{prop:odd-uniform-scalar-three-comparison}
Let $\pi$ and $\Sigma$ be the supercuspidal representation and normalized
Fourier parameter associated with fixed odd minimal type data of
Definition~\ref{def:odd-Fourier-data}. Every scalar quasi-character $\chi$
of Swan conductor three has the same local factors on $\pi$ and $\Sigma$,
for every spectral parameter and nontrivial additive character.
\end{proposition}
\begin{proof}
The cases $s_\Sigma\le9$ are already covered by
Theorem~\ref{thm:odd-high-scalar-comparison} and
Propositions~\ref{prop:swan-seven-scalar-comparison} and
\ref{prop:swan-nine-scalar-three-comparison}. Suppose
$s_\Sigma=e+4\ge11$, so $e\ge7$ is odd. Exact tame variation reduces to
$\chi(T)=1$ and $\chi|_{k^\times}=1$, and additive-character covariance
reduces to the canonical residue character. Write
\[
 C=c_3T^{-3}+c_2T^{-2},\qquad
 \eps_\chi=\eps_F(1/2,\chi,\psi_F).
\]
Initially assume that the root $d$ in
Lemma~\ref{lem:cubic-fourier-quadratic-induction} is defined over $k$.
Put
\[
 c=c_3d^3,\quad r=c^{-1/2},\quad z=db=Hu^{-e},\quad h=z+\alpha,
 \quad E'=E[v],\quad v^2+v=h,
\]
and set $\mathcal D(a)=\mathcal L_\vartheta(r^{-1}a,0)$,
$\mathfrak g_{\mathcal D}=-q^{-1/2}g_{\mathcal D}$, and
$\delta=\mathcal D(r^2v^2)$. The quadratic-induction lemma gives
\begin{equation}
 \mathcal A_\chi=\unr_B(q^{-1/2})
                         \mathcal F_\Psi^{(\infty,\infty)}\chi
 =\Ind_{W_{k((v^{-1}))}}^{W_B}
        \bigl(\unr(-\mathfrak g_{\mathcal D})\delta^{-1}\bigr).
 \label{eq:uniform-cubic-induction}
\end{equation}
Here and below the same notation denotes a character and its pullback.

\proofstep{1}{The exact Tate coefficient}\hypertarget{proofstep:2146188}{} 
Write $\theta=\xi_{\mathrm{FT}}$ and define the logarithmic Cartier
operator on $E$ by
\[
 \operatorname{Car}\left(\sum a_i u^i\right)=\sum a_{2i}^{1/2}u^i,
 \qquad A=\operatorname{Car}(\beta),\quad
 B_1=\operatorname{Car}(\beta h).
\]
The ordinary coefficient of $\theta$ relative to $du/u$ is $\beta$ on
$U_E^{(e+5)/2}$, by \eqref{eq:odd-type-ordinary} and integration by parts
in its Artin--Schreier factor. The quadratic extension has break $e$;
the trace differential $du/u$ has order $e-1$ on $E'$. For
\[
 \Theta_0=\delta^{-1}(\theta\circ N_{E'/E}),\qquad
 C'=\beta+rzv+B_1+A(1+v),
\]
the case $e=7$ has Swan conductor $\Sw_{E'}\Theta_0=e+8$,
ordinary cutoff $(e+9)/2$, and $v_{E'}(C')=-2e-8$.
If $e\ge9$, then $\Sw_{E'}\Theta_0=2e$, the ordinary cutoff is
$e+1$, and $v_{E'}(C')=-3e$.
Indeed the restriction of $\theta$ has Swan $e+8$, whereas $\delta$ has
Swan $2e$, so the conductors are unequal. For $y=a+fv$ in the indicated
ordinary subgroup,
\[
 N(1+y)=1+f+a^2+af+f^2h.
\]
The term $\beta af$ has positive valuation. Cartier transfers the two
square terms, giving the coefficient
$\beta+B_1+A(1+v)$ for the norm pullback. The ordinary differential of
$\delta^{-1}$ is $rv\,dv$, whose coefficient for $dv/z=du/u$ is $rzv$.
This proves the coefficient assertion and its valuation in the two cases above.

Set
\[
 x=\beta/z=1/(dT),\quad k_1=A/z,\quad l_1=B_1/z,\quad f=C'/z.
\]
The even-power decomposition gives
\[
 B_1^2+A^2h=z\beta,\qquad x=l_1^2+k_1^2h,\qquad dx=k_1^2dz.
\]
Define
\[
\begin{split}
 p&=x^2+(1+r)x+r^2z,\qquad
 r_0=xk_1+r(k_1+l_1)+k_1l_1+r^2\alpha,\\
 U&=p/x^2,\qquad \Phi=\Res_E(xr_0p^{-1}dz).
\end{split}
\]
Since $v_E(dx)\ge-4$ and $v_E(dz)=-e-1$, one has
\[
 v_E(k_1)\ge(e-3)/2,\qquad v_E(l_1)=-2.
\]
The second assertion follows because $v_E(k_1^2h)\ge-3$, whereas
$v_E(x)=-4$. Expanding the quadratic norm gives $Nf=p+r_0$.
Every term of $r_0$ has valuation at least $-2$, while
\[
 v_E(p)=\begin{cases}-8,&e=7,\\-e,&e\ge9.\end{cases}
\]
Consequently, for $q_0=r_0/p$,
\begin{equation}
 v_E(q_0)\ge
 \begin{cases}6,&e=7,\\e-2,&e\ge9,
 \end{cases}
 \qquad
 v_E(q_0)\ge(e+5)/2.
 \label{eq:uniform-cubic-q-depth}
\end{equation}
Then
\[
 U=1+(c_2/c_3)T+bT^2/c_3,\qquad
 NC'=\beta^2U(1+q_0),\qquad q_0=r_0/p,
\]
and \eqref{eq:uniform-cubic-q-depth} puts $1+q_0$ in the ordinary subgroup
of $\theta$. Its value is $\Psi(\Phi)$. Also
\[
 \psi_{E'}(C')=\psi_E(rz+A)=\psi_E(\beta).
\]
The $rz$ term has zero logarithmic residue, while the residues of $A$
and $\beta$ have the same absolute trace.

\proofstep{2}{The middle quotient and its arithmetic sign}\hypertarget{proofstep:2148703}{} 
Put
\[
 \delta_e=(-1)^{[k:\mathbb F_2](e^2-1)/8}.
\]
The quadratic induction constant for $E'/E$ is $\Psi(\alpha)$: apply
Lemma~\ref{lem:odd-rank-one-integral} to $\AS(z+\alpha)$, whose coefficient
is $z$ and whose value at $z$ is $\Psi(\alpha)$.
For $e=7$, the odd-Swan integral has no middle quotient. The unramified
inducing line in \eqref{eq:uniform-cubic-induction} contributes
$(-\mathfrak g_{\mathcal D})^{2e+8}=\mathfrak g_{\mathcal D}^{2e}$.

For $e\ge9$, averaging the rank-one integral over $U_{E'}^{e+1}$ leaves
the middle quotient $U_{E'}^e/U_{E'}^{e+1}$, with representatives
$1+a/v$, $a\in k$. Each additive coset has volume $q^{2e-1}$, and the
central normalization is $q^{2e-1/2}$. Its normalized sum therefore has
the factor $q^{-1/2}$. The exact norms are
\[
 N(1+a/v)=1+(a+a^2)/h.
\]
The $\theta$-phase and the additive phase combine to
\[
 \psi_E\bigl((a(B_1+A)+a^2\beta)/h\bigr)
       =\psi_E(aA/h)=1.
\]
Here $\operatorname{Car}(\beta/h)=B_1/h$, and $v_E(A/h)>0$.
On $B'=k((v^{-1}))$, rank-one reciprocity gives
\[
 \delta(1+a/v)=\mathcal D(r^2a^2)^{-1}.
\]
After tame pullback of degree $e$ and the bijective reindexing
$a\mapsto r^2a^2$, the remaining middle sum is
\[
 q^{-1/2}\sum_{a\in k}Q_{\mathcal D}(a)^e
       =\delta_e\mathfrak g_{\mathcal D}^{-e},
 \qquad Q_{\mathcal D}(a)=\mathcal D(a)^{-1},
\]
by Lemma~\ref{lem:quadratic-witt-gauss-parity}. The unramified inducing
line contributes $(-\mathfrak g_{\mathcal D})^{3e}
=-\mathfrak g_{\mathcal D}^{3e}$.
Using the exact norm above, and dividing by the two rank-one factors of
$\theta$, we obtain
\begin{equation}
\begin{split}
 \frac{\eps_E(1/2,\mathcal A_{\chi,E}\theta,\psi_E)}
      {\eps_E(1/2,\theta,\psi_E)^2}
 ={}&\sigma_e\Psi(\alpha)\mathfrak g_{\mathcal D}^{2e}
       \delta(C')\theta(U)^{-1}\Psi(\Phi)\psi_E(\beta),\\
 \sigma_e={}&\begin{cases}1,&e=7,\\-\delta_e,&e\ge9.
                   \end{cases}
\end{split}
 \label{eq:uniform-cubic-tate-ratio}
\end{equation}
No ordinary evaluation of $\theta(U)$ has been used.

\proofstep{3}{The convolution normalization in both conductor ranges}\hypertarget{proofstep:2150772}{} 
Put
\[
 t=\Sw_E(\mathcal A_{\chi,E}\theta)=\max(2e+8,3e),\qquad
 S=\Sw_F(\Sigma\chi)=\max(e+4,12).
\]
The prescribed quartic normalization is
$\kappa=-\delta_e q^{-1/2}$, since replacing $e$ by $e+8$ leaves
$\delta_e$ unchanged. In \eqref{eq:fourier-convolution-factor},
\[
 \det W(T)^3=q^6\xi_{\mathrm{odd}}(T)^3,\quad
 \det R(c_3)=\xi_{\mathrm{odd}}(c_3),\quad
 \eps_0(\chi,dT/T)=q\eps_\chi.
\]
Induction of the dimension-zero quotient cancels the tame induction
constants. For a wild representation $V$ of rank $r_V$ and a differential
$\omega$ of order $n_\omega$, the normalization used here is
\[
 \eps_0(V,\omega)
   =q^{a(V)/2+r_Vn_\omega}
      \eps_E(1/2,V,\psi_{E,\omega});
\]
its unramified-twist exponent is $a(V)+r_Vn_\omega$.

On $E$, $dx_B$ has order $e-1$. Replacing the raw transform
$H_\chi$ by $\unr(q^{1/2})\mathcal A_\chi$ contributes
$q^{(t+2e)/2}$, because its unramified exponent is
$(t+2)+2(e-1)=t+2e$. Converting its modified epsilon quotient to central
factors contributes $q^{t/2-(e+4)}$.
The determinant and scalar modified-factor term
$\det W(T)^3\eps_0(\chi,dT/T)^{-2e}$ contributes exponent $6-2e$.
The factor $\kappa^S$ contributes $-S/2$, and the logarithmic central
conversion in rank four contributes $-(S-4)/2$.
Together with the two contributions just computed, the total exponent is
\[
 (6-2e)+\frac{t+2e}{2}+\frac t2-(e+4)-\frac S2-\frac{S-4}{2}
 =t-2e-S+4=0
\]
in each range. The sign of $\kappa^S$ is
$\sigma_e$.

Finally $dx_B=b^{-1}du/u$, and
\eqref{eq:airy-full-determinant} gives the exact differential-change
factor
\[
 \det\mathcal A_{\chi,E}(b^{-1})=\eps_\chi^e.
\]
The Artin--Schreier part has value one here. Thus convolution gives
\begin{equation}
 \eps_F(1/2,\Sigma\chi,\psi_F)
 =\sigma_e\xi_{\mathrm{odd}}(T)^3\xi_{\mathrm{odd}}(c_3)^{-1}
       \eps_\chi^{-e}
 \frac{\eps_E(1/2,\mathcal A_{\chi,E}\theta,\psi_E)}
      {\eps_E(1/2,\theta,\psi_E)^2}.
 \label{eq:uniform-cubic-convolution}
\end{equation}
The two $\sigma_e$ factors cancel exactly. Equations
\eqref{eq:uniform-cubic-tate-ratio} and
\eqref{eq:uniform-cubic-convolution} therefore yield
\begin{equation}
\begin{split}
 \eps_F(1/2,\Sigma\chi,\psi_F)
 ={}&\xi_{\mathrm{odd}}(T)^3\xi_{\mathrm{odd}}(c_3)^{-1}
       \eps_\chi^{-e}\Psi(\alpha)\mathfrak g_{\mathcal D}^{2e}\\
 &\quad\cdot\delta(C')\theta(U)^{-1}\Psi(\Phi)\psi_E(\beta).
\end{split}
 \label{eq:uniform-cubic-arithmetic-reduction}
\end{equation}

\proofstep{4}{The Witt comparison and its constant}\hypertarget{proofstep:2153292}{} 
The exact scalar sheaf in
Lemma~\ref{lem:cubic-fourier-quadratic-induction} is
$\chi_E=\mathcal D(x^2+x)\AS_\Psi(\alpha x)$.
Put $\eta=\AS_{\Psi,E}(\beta)\chi_E^{-1}$.
We need the following ordinary value, valid for every $q_0\in\pp_E^6$:
\begin{equation}
 \chi_E(1+q_0)
 =\Psi\Res_E q_0
       \bigl(r^{-2}x^2+(r^{-2}+r^{-1})x\bigr)dx.
 \label{eq:uniform-cubic-scalar-ordinary}
\end{equation}
Indeed the Witt subtraction in
Lemma~\ref{lem:cubic-fourier-quadratic-induction} gives
\[
 \chi_E=\mathcal L_\vartheta(ax,0)
             \AS_\Psi(r^{-2}x^3+\lambda x),
 \quad a=r^{-1}+r^{-1/2},\quad\lambda=\alpha+r^{-3/4}.
\]
We use the length-two Schmid--Witt residue formula
\cite[Proposition~3.5]{Thomas05}. For characteristic-zero Laurent lifts
$X,Q$ of $x,q_0$, the second ghost component of $(ax,0)$ is $a^2X^2$.
All terms after $dQ$ in $d\log(1+Q)$ have zero residue after multiplication
by $X^2$, since $v(X^2)=-8$ and $v(QdQ)\ge11$. Integration by parts gives
\[
 \Res(a^2X^2dQ)=-2\Res(a^2XQ\,dX).
\]
Its central character is $\Psi\Res_E(a^2xq_0dx)$.
For the Artin--Schreier factor, $v_E(q_0dq_0)\ge12$: at initial order
six its leading derivative vanishes, and at larger order the assertion
is automatic. Thus its logarithmic terms after $dq_0$ also have zero
residue. Integration by parts leaves
$\Res_Eq_0(r^{-2}x^2+\lambda)dx$, whose linear term has zero residue.
This proves \eqref{eq:uniform-cubic-scalar-ordinary}.

By \eqref{eq:uniform-cubic-q-depth}, the first omitted term in
$zx\,d\log(1+q_0)$ has valuation at least
$-(e+4)+2v_E(q_0)-1\ge0$. Hence
\[
 \AS(zx)(1+q_0)=\Psi\Res_Eq_0d(zx).
\]
Together with \eqref{eq:uniform-cubic-scalar-ordinary}, $dx=k_1^2dz$,
and $q_0p=r_0$, this gives
\begin{equation}
 \eta(1+q_0)=\Psi(\Phi+J),\qquad
 J=\Res_Er^{-2}r_0dx.
 \label{eq:uniform-cubic-ordinary-correction}
\end{equation}
The algebra is the exact identity
\[
 d(zx)+\bigl(r^{-2}x^2+(r^{-2}+r^{-1})x\bigr)dx
       =x\,dz+r^{-2}p\,dx.
\]

Put $Z=x^2+x+r^2v^2$ and $\delta=\mathcal D(r^2v^2)$. Arithmetic Witt
polarization gives
\[
 \eta|_{E'}=\delta\mathcal D(Z)^{-1},\qquad
 Z=f^2+k_1^2(v+1).
\]
For the first identity use
$\AS(hx)=\AS(v^2(x^2+x))$, since the difference of the parameters is
$(vx)^2+vx$. The second identity is a direct expansion.
Now
\[
 v_{E'}\bigl(k_1^2(v+1)\bigr)\ge e-6>0.
\]
Thus $\mathcal D(k_1^2(v+1))$ is the trivial local character, because
the Artin--Schreier--Witt map is bijective on Witt vectors in the maximal
ideal. Also $\mathcal D(f^2)(f)=1$: Frobenius reduces its first component
to $r^{-1/2}f$, and the Schmid--Witt ghost residue is a constant times
$\Res(FdF)=0$. Polarization therefore gives
\begin{equation}
 \mathcal D(Z)(f)=\Psi(M),\qquad
 M=\Res_{E'}r^{-2}f k_1^2(v+1)df.
 \label{eq:uniform-cubic-witt-residue}
\end{equation}

We claim $\Psi(M)=\Psi(J)$. Write $f=f_0+f_1v$, with
$f_0=x+l_1+k_1$ and $f_1=r+k_1$. Since $dv=dz$, direct multiplication gives
\[
 \Tr_{E'/E}(f(v+1)df)
       =f_0df_0+h f_1df_1+f_0f_1dz.
\]
Moreover $f_0f_1+r_0=rx+k_1^2+r^2\alpha$. Trace-residue compatibility
therefore gives
\[
 M+J=\Res_Er^{-2}k_1^2
   \bigl(f_0df_0+h f_1df_1+(rx+k_1^2+r^2\alpha)dz\bigr).
\]
The last three polynomial terms have zero residue, since
$\Res_E(xdx)=0$, $k_1^4dz=d(k_1^4z)$, and $k_1^2dz=dx$.
Write $a\equiv b$ when their difference has absolute trace zero. Cartier
gives
\[
 \Res_E(a^2\omega)\equiv\Res_E(a\operatorname{Car}\omega),
 \qquad \operatorname{Car}(g\,dg)=dg.
\]
Thus, with equalities under $\equiv$ only after absolute trace,
\[
\begin{split}
 M+J
 &\equiv\Res_E\bigl(r^{-1}k_1df_0+r^{-1}hk_1^2dk_1
                              +r^{-2}hk_1^3dk_1\bigr)\\
 &=\Res_E\bigl(r^{-1}k_1dl_1+r^{-2}hk_1^3dk_1\bigr)\\
 &\equiv\Res_E\bigl(r^{-1}k_1dl_1+r^{-1}l_1\,dk_1
                                      +r^{-2}xk_1dk_1\bigr)\\
 &=\Res_Er^{-2}xk_1dk_1=0.
\end{split}
\]
In the second line use $k_1dx=k_1^3dz$, $\Res_E(k_1dk_1)=0$, and
$d(hk_1^3)=k_1^3dz+hk_1^2dk_1$. In the third use
$hk_1^3dk_1=(x+l_1^2)k_1dk_1$ and apply Cartier again. The last residue
vanishes because $v_E(k_1)\ge2$ implies $v_E(k_1dk_1)\ge4$, while
$v_E(x)=-4$. This proves the claim.

Finally $\eta(x^2)=1$. The Artin--Schreier factor is trivial on squares;
the square of the Witt factor evaluated at $x$ has phase
\[
 \Res_Er^{-1}(x^2+x)dx/x=\Res_Er^{-1}(x+1)dx=0.
\]
Using $Nf=p(1+q_0)$, norm transitivity for characters, and
\eqref{eq:uniform-cubic-ordinary-correction}--\eqref{eq:uniform-cubic-witt-residue},
we obtain
\[
 \eta(U)=\eta(p)=\eta(Nf)\eta(1+q_0)^{-1}
       =\delta(f)\Psi(J)\Psi(\Phi+J)=\delta(f)\Psi(\Phi).
\]

To fix its constant, evaluate the determinant
\eqref{eq:airy-full-determinant} and the quadratic induction
\eqref{eq:uniform-cubic-induction} at $z=db$. Its valuations in $B$ and
$B'$ are $-1$ and $-2$ respectively. The Artin--Schreier part of
\eqref{eq:airy-full-determinant} has value one. The quadratic determinant
character is $\AS(z+\alpha)$ and has value $\Psi(\alpha)$ at $z$.
Consequently
\[
 \eps_\chi^{-1}
   =\Psi(\alpha)\mathfrak g_{\mathcal D}^{-2}\delta_{B'}(z)^{-1}.
\]
Since $E'/B'$ is tame of degree $e$ and $e$ is odd,
\[
 \Psi(\alpha)\mathfrak g_{\mathcal D}^{2e}\delta(z)
       =\eps_\chi^e.
\]
Using $C'=zf$ gives the exact full-character identity
\begin{equation}
 \Psi(\alpha)\mathfrak g_{\mathcal D}^{2e}\delta(C')\Psi(\Phi)
  =\eps_\chi^e\AS_{\Psi,E}(\beta)(U)
                        \chi(N_{E/F}U)^{-1}.
 \label{eq:uniform-cubic-full-witt-identity}
\end{equation}

\proofstep{5}{The common type expression and descent}\hypertarget{proofstep:2158806}{} 
Both scalar type formulas have the common central expression
\[
 \xi_{\mathrm{odd}}(T)^3\xi_{\mathrm{odd}}(c_3)^{-1}
 \xi_{\mathrm{odd}}(U)^{-1}\chi(N_{E/F}U)^{-1}\psi_E(\beta).
\]
Indeed $\beta+C=c_3T^{-3}U$; in the high range
$\chi((1+(c_2/c_3)T)^4)=1$ and $\eps_\chi^4=1$, while in the low
range $\chi((c_3T^{-3})^4)=1$. Also
$\psi_F(\Tr_{E/F}\beta)=\psi_E(\beta)$ by the residue of $d\beta$,
including the inseparable case. Substituting
\eqref{eq:uniform-cubic-full-witt-identity} into
\eqref{eq:uniform-cubic-arithmetic-reduction} gives precisely this
expression, since $\theta=\xi_{\mathrm{odd}}\AS(\beta)$.

If a cubic constant extension was needed to choose \(d\), the
Fourier normalization, Weil epsilon factor, and exact type expression
all cube under that extension; the unramified restriction sign is one
in odd degree. Hence the original ratio is a cube root of unity.
We apply the descent at the end of
Proposition~\ref{prop:swan-nine-scalar-three-comparison} after the
same removal of tame and unramified character parts. The only
change in its sheaf construction is the tame pullback
\(b=\lambda u^{-e}\) in place of \(b=\lambda u^{-5}\);
it preserves lissity on the torus and at infinity and the field
of the Frobenius traces. Thus, for
\(K_0=\mathbf Q(\zeta_{2^N})\) containing the remaining
two-power character values and \(\sqrt q\), the type expression,
the convolution factors, and the local Weil factor isolated by
\eqref{eq:loc-line} all lie in \(K_0\). Since \(K_0\) has
no nontrivial cube root of unity, the comparison descends.

Undo tame variation. Both twists have Swan $\max(s_\Sigma,12)$ and
trivial Euler factors. Their common spectral dependence and the
established determinant/additive-character covariance give every
spectral parameter and nontrivial additive character.
\end{proof}

\subsubsection{Wild quartic Fourier induction}

\begin{proposition}[The separable quartic scalar transform]
\label{prop:scalar-five-separable-fourier}
Let \(\chi\) be a character of Swan conductor five and order eight,
normalized by \(\chi(T)=1\) and \(\chi|_{k^\times}=1\).
Its local Fourier transform is induced from a character of Swan four
of a separable totally ramified quartic extension of \(B\).
That extension has different exponent four and induction constant
one for the differential \(dx_B\).
\end{proposition}
\begin{proof}
The ordinary coefficient is
\[
 C(T)=c_5T^{-5}+c_4T^{-4}+c_3T^{-3},\qquad c_5c_4\ne0;
\]
the coefficient \(c_4\) is nonzero precisely because the wild character
has order eight. Put
\[
 G_\chi=q^{-1/2}\sum_{a\in k}\chi(1+aT^2)^{-1}.
\]
Let \(K_\chi=k((z))\), with
\[
 b=c_5z^{-4}+c_4z^{-3}+c_3z^{-2}.
\]
The extension \(K_\chi/B\) is separable, totally ramified of degree four,
with different exponent four, and
\begin{equation}
 H_\chi\simeq\unr_B(-q^{1/2}G_\chi^{-1})
       \Ind_{W_{K_\chi}}^{W_B}
          \bigl(\chi_{K_\chi}\AS_{\Psi,K_\chi}(C(z))\bigr).
 \label{eq:scalar-five-separable-fourier}
\end{equation}
Thus \(\mathcal B_\chi=\unr_B(q^{-1/2})H_\chi\)
is induced by the Swan-four character
\begin{equation}
 \eta=\unr_{K_\chi}(-G_\chi^{-1})
                   \chi_{K_\chi}\AS_{\Psi,K_\chi}(C(z)).
 \label{eq:scalar-five-separable-eta}
\end{equation}

For \(x_B=b^{-1}\), the wild induction constant is
\(\lambda_{K_\chi/B}(\psi_{B,dx_B})=1\).
To compute the Fourier line, realize the character on the
affine \(x=T^{-1}\) line by \(\chi^{-1}(1+xT)\) as in
Lemma~\ref{lem:rank-one-extension-traces}. Work over \(K_\chi\)
and write \(X=z^{-1}\), \(w=zt\), \(x=X+w\).
The value of the integrand at \(X\) is
\(\chi_{K_\chi}\AS_{\Psi,K_\chi}(C(z))\), where
\(\chi_{K_\chi}\) denotes \(\chi\) with \(z\) in place of \(T\).
Put \(P=T+XT^2\). Modulo \(T^6\) the ratio of the linear units is
\[
 \frac{1+(X+w)T}{1+XT}
  =(1+wP)\bigl(1+wX^2T^3+(wX^3+w^2X^2)T^4
                    +(wX^4+w^3X^2)T^5\bigr).
\]
In degree five the two contributions to \(w^2X^3\) cancel.
The ordinary law on the second factor cancels the Fourier term
\(bw\) in degree one in \(w\). The quotient of the integrands is
therefore
\[
 \chi^{-1}(1+ztT+tT^2)\,\AS_\Psi(c_4t^2+c_5zt^3).
\]
For the arithmetic identification first regard \(X,w\) as
independent affine coordinates. Use the character sheaf on the
principal units modulo \(T^6\), with norm pullback over residue
extensions. On \(U^3/U^6\) this norm is coefficientwise trace.
Thus the unit identity gives equality of traces over every
residue extension, and the argument of
Lemma~\ref{lem:stationary-witt-line} gives the isomorphism
before substitution of \(X=z^{-1},\,w=zt\).
The quotient is lisse on \(\mathbb A^1_{k[[z]]}\). Its special
fibre is \(Q^{-1}\) for \(Q(t)=\chi^{-1}(1+tT^2)\), since
\(Q^2=\AS_\Psi(c_4t^2)\). By Lemma~\ref{lem:stationary-witt-line}
its degree-one compact cohomology has Frobenius
\(-q^{1/2}G_\chi^{-1}\).
Lemma~\ref{lem:scalar-four-specialization} embeds this line into
the generic compact cohomology of the quotient. Restoring the value
at \(X\) gives a line in the restriction of \(H_\chi\), since
\(x=X+zt\) is an affine isomorphism over \(K_\chi\) and the input
and Fourier shifts place \(H_c^1\) in degree \(-1\).
The critical map is separable of degree four, and \(H_\chi\) is
irreducible of rank four and Swan five. Frobenius reciprocity proves
\eqref{eq:scalar-five-separable-fourier}.  The derivative of
\(b^{-1}\) has \(z\)-valuation four, giving the different exponent.
On \(U_{K_\chi}^3\), the ordinary differential of \(\eta\) is
\[
 (C+zC')\,dz/z=c_4z^{-4}\,dz/z,
\]
so its Swan conductor is four.  Relative to \(d\log b\), its
ordinary coefficient is \(D=b/z\).

For the induction constant, take the tame cubic resolvent
\(B_3=k((r))\), where
\[
 b=c_4r^{-3}+c_3r^{-2}.
\]
There is an arithmetic permutation decomposition
\begin{equation}
 \Ind_{W_{K_\chi}}^{W_B}\mathbf1
  =\mathbf1\oplus\Ind_{W_{B_3}}^{W_B}
       \AS_{\Psi,B_3}
        \left((c_5/c_4)r^{-1}+c_5c_3/c_4^2\right).
 \label{eq:scalar-five-cubic-resolvent}
\end{equation}
Indeed, write the quartic as
\(z^4+a z^2+d z+c=0\), with
\(a=c_3/b\), \(d=c_4/b\), \(c=c_5/b\).
A nonzero root of its additive kernel satisfies
\(r^3+ar+d=0\).  The quotient by translation by \(r\) has coordinate
\(w=z^2+rz\).  Dividing its quadratic equation by
\((a+r^2)^2\) gives the Artin--Schreier parameter
\[
 c/(a+r^2)^2=(c_5/c_4)r^{-1}+c_5c_3/c_4^2.
\]
For each \(r\) the difference of the two fibre indicators of
\(z\mapsto w\) on the four roots spans a line. The three lines
are pairwise orthogonal since different partitions meet in
singletons. They exhaust the augmentation space. The stabilizer
of the partition fixes \(r\), the sum of the roots in either
pair, and acts on the line by the sign of its action on the
two \(w\)-values. This is exactly the displayed Artin--Schreier
character. The cubic is transitive since \(v_B(r)=1/3\).
Inducing this line proves \eqref{eq:scalar-five-cubic-resolvent}, including
its constant term and Frobenius action.

The trace differential is
\[
 dx_B=\frac{c_4r^2}{(c_4+c_3r)^2}\,dr.
\]
For this differential the Swan-one character in
\eqref{eq:scalar-five-cubic-resolvent} has stationary coefficient
\[
 c_5r^{-4}+(c_5c_3^2/c_4^2)r^{-2}.
\]
It is a square, so its Artin--Schreier value is one.  Its product
with \(dx_B\) is \((c_5/c_4)r^{-2}dr\), which has zero residue.
Lemma~\ref{lem:odd-rank-one-integral} gives epsilon one, and the tame
cubic induction constant for \(dx_B\) is one.  This proves the
asserted wild induction constant.
\end{proof}

\begin{lemma}[The ordinary coefficient after wild quartic restriction]
\label{lem:scalar-five-wild-ordinary}
Let \(b=\lambda u^{-e}\), where \(e\ge1\) is odd, put
\(s_\Sigma=e+4\), and let \(M=EK_\chi\).
The restriction of \(\xi_{\mathrm{FT}}\) to \(M\) has Swan
\(3e+16\).  Relative to the trace of \(du/u\), its ordinary
coefficient on \(U_M^{(3e+17)/2}\) is \(\beta\).
\end{lemma}
\begin{proof}
The compositum is a field, with degrees four over \(E\) and \(e\)
over \(K_\chi\).  Different transitivity gives
\[
 d(M/E)=(e-1)+4e-4(e-1)=e+3.
\]
The nontrivial rank-three constituent in
\eqref{eq:scalar-five-cubic-resolvent} has break \(1/3\); after tame
restriction to \(E\), its break is \(e/3<s_\Sigma\).
Hence \(\xi_{\mathrm{FT}}\otimes
\Ind_{W_M}^{W_E}\mathbf1\) has Artin conductor
\(4(s_\Sigma+1)\).  Conductor induction gives Swan
\(4s_\Sigma-e=3e+16\) on \(M\).  The trace logarithmic
differential has order \(e-1\).

Retain the additive quartic equation
\[
 z^4+a z^2+d z+c=0,\qquad
 a=c_3/b,\quad d=c_4/b,\quad c=c_5/b.
\]
Its nonzero displayed coefficients have \(E\)-valuation \(e\).
For \(n=(3e+17)/2\) and
\(x=\sum_{i=0}^3x_i z^i\in\pp_M^n\), the distinct basis
weights modulo four give
\[
 v_E(x_i)\ge N_i:=\left\lceil\frac{(3-2i)e+17}{8}\right\rceil.
\]
The exact trace and second elementary coefficient are
\[
 \Tr_{M/E}x=d x_3,
\]
\begin{equation}
 \begin{split}
 e_2(x)={}&a x_1^2+a^2x_2^2+(a^3+ac+d^2)x_3^2\\
          &+d x_0x_3+d x_1x_2+ad x_2x_3.
 \end{split}
 \label{eq:scalar-five-wild-norm-second}
\end{equation}
For odd \(e\), the displayed ceilings satisfy
\(N_0+N_3=N_1+N_2=5\), and every term in
\eqref{eq:scalar-five-wild-norm-second} has valuation at least
\(e+5=s_\Sigma+1\).  They also give
\(e+N_3\ge(e+5)/2\).
The third elementary coefficient has valuation at least
\(\lceil3n/4\rceil\ge e+5\), and the fourth has valuation at least
\(n\ge e+5\).  Therefore
\[
 N_{M/E}(1+x)\equiv1+\Tr_{M/E}x
                                     \pmod{\pp_E^{s_\Sigma+1}}.
\]
The trace belongs to the original ordinary range
\(\pp_E^{(s_\Sigma+1)/2}\).  Applying its ordinary
character proves
\[
 (\xi_{\mathrm{FT}}\circ N_{M/E})(1+x)
                      =\psi_M(\beta x).
\]
This proves the coefficient assertion without a conductor-only
substitution or an omitted quadratic norm term.
\end{proof}

\begin{proposition}[Scalar Swan five of wild order eight]
\label{prop:odd-scalar-five-nondegenerate-comparison}
For odd minimal quartic type data, every scalar test of Swan conductor
five whose restriction to \(U_F^1\) has order eight has matching local factors on
\(\pi\) and \(\Sigma\), for all spectral parameters and all
nontrivial additive characters.
\end{proposition}
\begin{proof}
The previously proved small-conductor cases dispose of
\(s_\Sigma<5\).  Put \(s_\Sigma=e+4\), with \(e\ge1\) odd.
We use additive covariance to reduce to the fixed logarithmic character, and use Lemma~\ref{lem:odd-scalar-tame-variation} to replace the scalar test by the normalized representative in its tame and unramified orbit.  Set
\[
 \zeta_\chi=\chi(1+(c_4/c_5)T+(c_3/c_5)T^2),\qquad
 \eps_\chi=\zeta_\chi^{-1}.
\]
The second equality is the odd-Swan scalar Tate formula.  Also
\(G_\chi^4=\delta_3=(-1)^f\), \(G_\chi^8=1\).
Keep the \(\xi_{\mathrm{FT}}\), and use
\(M=EK_\chi\), \(D=b/z\), and
\[
 \Theta=(\xi_{\mathrm{FT}}\circ N_{M/E})
                    (\eta\circ N_{M/K_\chi}).
\]
The two Swan conductors are \(3e+16\) and \(4e\), with ordinary
coefficients \(\beta,D\) relative to the trace of \(du/u=d\log b\).

\proofstep{1}{The convolution normalization}\hypertarget{proofstep:2168699}{} 
Put
\[
 \delta_e=(-1)^{f(e^2-1)/8},\quad
 S=\max(s_\Sigma,20),\quad N=\max(4s_\Sigma,5e).
\]
In \eqref{eq:fourier-convolution-factor}, the determinant and scalar
modified factors contribute \(q^{10-4e}\), quartic normalization and
logarithmic conversion contribute \((-\delta_e)^S q^{-S+2}\),
replacement of \(H_\chi\) by \(\mathcal B_\chi\) contributes
\(q^{(N+4e)/2}\), and modified-to-central conversion of the quotient
on \(B\) contributes \(q^{(N-4s_\Sigma)/2}\).  Their total exponent
is
\[
 10-4e-S+2+(N+4e)/2+(N-4s_\Sigma)/2
       =4-4e-S+N=0.
\]
The wild induction constant for \(K_\chi/B\), at \(dx_B\), is one
by Proposition~\ref{prop:scalar-five-separable-fourier}.
The tame degree-\(e\) step \(M/K_\chi\) uses a differential of
\(K_\chi\)-order four, so its induction constant is also one: the
change from an order-zero differential contributes a permutation sign
to an even power.  All denominator constants are one.
Finally the differential change contributes \(\eta(x_B)^e\), and
the formula \eqref{eq:scalar-five-separable-eta} gives
\[
 \eta(x_B)=G_\chi^{-4}\zeta_\chi^{-1}
          =\delta_3\eps_\chi.
\]
Its Artin--Schreier value is one, since
\(C(z)d\log(b^{-1})=c_4z^{-5}dz\).
Indeed the change from \(d\log b\) to \(dx_B=x_B\,d\log b\)
on \(M\) evaluates the two characters at the norms \(x_B^4\)
and \(x_B^e\). The first value cancels the denominator.

One can also change the differential over \(E\) before induction.
In \eqref{eq:scalar-five-cubic-resolvent} we have
\(x_B=r^3/(c_4+c_3r)\), whence
\[
 \Res_{B_3}\left(\left((c_5/c_4)r^{-1}+c_5c_3/c_4^2\right)
                     d\log x_B\right)=0 .
\]
Thus the determinant of the quartic permutation at \(x_B\) is
the tame cubic sign \(\delta_3\) by \eqref{eq:odd-tame-permutation}.
It follows that
\(\det\mathcal B_\chi(x_B)=\delta_3\eta(x_B)=\eps_\chi\).
The permutation for \(M/E\) is the restriction of the quartic one,
so its determinant at \(x_B\) is \(\delta_3^e=\delta_3\).
By transitivity the induction constant for \(M/E\) at \(dx_B\)
is one, hence at \(d\log b\) it is \(\delta_3\).
This gives the same multiplier
\(\delta_3\eps_\chi^e=\eta(x_B)^e\).
Consequently
\begin{equation}
 \eps_F(1/2,\Sigma\chi,\psi_F)
 =k_e\xi_{\mathrm{odd}}(T)^5\xi_{\mathrm{odd}}(c_5)^{-1}
       \eps_\chi^{-e}
       \frac{\eps_M(1/2,\Theta,\psi_M)}
            {\eps_E(1/2,\xi_{\mathrm{FT}},\psi_E)^4},
 \label{eq:scalar-five-separable-convolution}
\end{equation}
where \(k_e=\delta_3\) for \(e<16\), and
\(k_e=-\delta_3\delta_e\) for \(e>16\).

\proofstep{2}{The norms and the Tate quotient}\hypertarget{proofstep:2170315}{} 
Define
\[
 A=N_{M/E}(1+D/\beta),\quad
 Y=N_{M/K_\chi}(\beta+D),\quad
 P_C=N_{E/F}(\beta+C).
\]
The quartic equation gives
\[
 A=1+(c_4/c_5)T+(c_3/c_5)T^2+(b/c_5)T^4
    =(T^5/c_5)(\beta+C).
\]
Lemma~\ref{lem:scalar-four-weierstrass-norm}, with
\(v=\lambda/b\), gives
\[
 Y=\lambda^{-4}b^{s_\Sigma}J_e(z,\lambda/b)
                         \frac{P_C(z)}{C(z)^4}.
\]
Here \(\lambda/b\) starts in degree four in \(z\).  Its first
Weierstrass correction is therefore in degree five, and
\[
 \chi_{K_\chi}(J_e)=\Psi(\lambda[u^e](1/T))=\psi_E(\beta).
\]
Thus the complete value is
\begin{equation}
 \chi_{K_\chi}(Y)
       =\zeta_\chi^{s_\Sigma}\chi(P_C/C^4)\psi_E(\beta).
 \label{eq:scalar-five-separable-second-norm}
\end{equation}
The Artin--Schreier factors satisfy the exact cancellation
\[
 \AS_{\Psi,E}(\beta)(A)
 \AS_{\Psi,K_\chi}(C)(Y)=1,
\]
because their transferred exponent is the residue of
\(\beta d\log(1+D/\beta)+D d\log(\beta+D)=dD\).

If \(e<16\), the product Swan is \(3e+16\), which is odd.
Lemma~\ref{lem:scalar-five-wild-ordinary} and the odd-Swan Tate
integral give the quotient
\(\xi_{\mathrm{FT}}(A)^{-1}\eta(Y)^{-1}\).
If \(e>16\), its Swan is \(4e\).  At the middle group
\(U_M^{2e}\), the first character is already ordinary, because
\[
 2e\ge(3e+17)/2.
\]
Its value cancels the \(\beta\) part of the additive middle term.
The remaining middle sum is
\[
 q^{-1/2}\sum_{a\in k}\chi(1+az^2)^{-e}
         =\delta_eG_\chi^e.
\]
Indeed \(C(z)d\log b=c_4z^{-5}dz\), the Artin--Schreier factor is
trivial on square principal units, and the tame norm of such a unit
is its \(e\)-th power.  The final equality is the same quadratic
Gauss calculation as in
Lemma~\ref{lem:scalar-four-tame-middle-gauss}.
The Tate quotient is therefore
\[
 \xi_{\mathrm{FT}}(A)^{-1}\eta(Y)^{-1}
 \begin{cases}1,&e<16,\\ \delta_eG_\chi^e,&e>16.\end{cases}
\]
There are no residual additive terms:
\(\psi_M(\beta)=\psi_E(4\beta)=1=\psi_E(\beta)^4\), and
\(\psi_M(D)=\Psi\Res_{K_\chi}(c_4z^{-5}dz)=1\).

\proofstep{3}{Cancellation of norm and unramified factors}\hypertarget{proofstep:2172393}{} 
For \(e<16\), the norm \(Y\) has \(K_\chi\)-valuation
\(-4s_\Sigma\).  The inverse unramified value in \(\eta(Y)^{-1}\)
is \(G_\chi^{-4s_\Sigma}=\delta_3\).  It cancels \(k_e\), and
\eqref{eq:scalar-five-separable-second-norm} contributes
\(\eps_\chi^{s_\Sigma}\).  The result of
\eqref{eq:scalar-five-separable-convolution} is
\[
 \xi_{\mathrm{odd}}(\beta+C)^{-1}\psi_E(\beta)
           \chi(P_C/C^4)^{-1}\eps_\chi^4.
\]
For \(e>16\), the norm valuation is \(-5e\).  The inverse
unramified value is \(-G_\chi^{-5e}\); together with the middle sum
and \(k_e\), its product is
\[
 (-\delta_3\delta_e)(-G_\chi^{-5e})
          \delta_eG_\chi^e=\delta_3G_\chi^{-4e}=1.
\]
The remaining scalar value is
\(\eps_\chi^{-e}\zeta_\chi^{-s_\Sigma}=\zeta_\chi^{-4}=\chi(C^4)^{-1}\).
Hence
\[
 \xi_{\mathrm{odd}}(\beta+C)^{-1}\psi_E(\beta)\chi(P_C)^{-1}.
\]
These are precisely the high and low scalar formulas of
Lemma~\ref{lem:odd-scalar-gj}, since the residue of \(d\beta\) gives
\(\psi_E(\beta)=\psi_F(\Tr_{E/F}\beta)\), also for
inseparable quartic type data.  The conductors, trivial Euler factors,
additive covariance, and tame variation give all spectral parameters
and restore the omitted normalizations.
\end{proof}

\begin{proposition}[Scalar Swan conductor five]
\label{rev-odd-swan-five}
All scalar tests of Swan conductor five against odd minimal quartic types have matching local factors.
\end{proposition}
\begin{proof}

Apply Lemma~\ref{rev-odd-interpolation-result} at $m=5$.
It suffices to take $c_3,c_4,c_5$ nonzero over every finite residue
field. The wild restriction has order eight in this case. Indeed
eighth powers of principal units are in $U_F^8$, whereas
\[
 \chi((1+xT)^4)=\Psi(c_4x^4)
\]
is nontrivial for some $x\in k$ by bijectivity of Frobenius.
Proposition~\ref{prop:odd-scalar-five-nondegenerate-comparison}
therefore gives all the required comparisons. The six directions
and the two odd coprime extensions in the lemma restore the other
ordinary coefficients.
\end{proof}

\subsection{Stationary phase and the general odd-conductor comparison}\label{rev-odd-stationary-chart}

The rank-six calculation gives the stationary chart and the norm
corrections used in the general odd-conductor argument below.

\subsubsection{The first wild stationary chart}

Normalize \(\chi\) on the uniformizer and the residue units and take
\(\Psi=(-1)^{\Tr_{k/\mathbb F_2}}\).
Let \(\chi\) have Swan conductor seven and ordinary coefficient
\(C(z)=\sum_{j=4}^7 c_jz^{-j}\), with \(c_7c_6\ne0\).
For the variable \(b\) at infinity put
\[
 K=k((z)),\qquad b=zC(z),\qquad
 Q(y)=\chi^{-1}(1+yT^3),\qquad
 G=q^{-1/2}\sum_{y\in k}Q(y).
\]
Here \(Q\) also denotes the arithmetic rank-one sheaf defined by evaluating
the character on the indicated unit. Over any residue extension the
character is pulled back by the norm. Put \(D=\sqrt{c_7}/c_6\). Let
\(\kappa\) be the rank-one character on \(K\) whose pullback to
\(k((p)),\ p^2=z\), is \(Q(D/p)^{-1}\). The equivalence of étale
sites for a purely inseparable extension gives this descent with its
arithmetic Frobenius.
Write \(\chi_z\) for \(\chi\) with \(z\) in place of \(T\).

\begin{lemma}[Arithmetic induction in Fourier rank six]\label{rev-odd-stationary-chart-result}
For these data, the unnormalized local Fourier transform is
\begin{equation}\label{rev-odd-eq-7-1}
 H_\chi=\Ind_{W_K}^{W_B}
 \left(\unr_K(-\sqrt q\,G)\,
       \chi_z\AS_\Psi(C(z))\kappa\right).
\end{equation}
\end{lemma}
\begin{proof}

First,
\(\kappa^2=\AS_\Psi((c_7/c_6)z^{-1})\).
The character \(\kappa\) has Swan two: the sheaf \(Q\) has Swan two,
and pulling back by \(y=D/p\) and descending by Frobenius preserves that
Swan. For example, the Swan of \(Q\) follows by taking products of its
values over the roots of a polynomial. The map on the completion of the
unit group at infinity sends \(1+y_1/Y+y_2/Y^2+\cdots\) to
\(1+y_1T^3+y_2T^6+\cdots\). Its depth-two character has coefficient
\(c_6\ne0\), and its depth-three character is trivial.

To prove \eqref{rev-odd-eq-7-1}, realize the scalar on the affine line by the
linear units \(X\mapsto\chi^{-1}(1+TX)\). Reciprocity identifies its
character at \(X=\infty\) with \(\chi\) for the uniformizer \(1/X\).
Indeed the product over conjugates of a linear unit is the corresponding
normalized reciprocal polynomial. All calculations below are identities
of arithmetic character sheaves on the finite unit group modulo \(T^8\):
multiplication, restriction to the additive ordinary subgroup, and
specialization commute with norms over finite residue extensions.

Write \(B(X)=\sum_{j=4}^7c_jX^{j-1}\), and put
\(P_X=T+XT^2+X^2T^3\).
After changing \(X\) to \(X+w\) in the Fourier integrand and dividing by its value at \(X\), the quotient is \(\chi^{-1}(1+wP_X)\) times the Artin--Schreier sheaf with parameter
\begin{equation}\label{rev-odd-eq-7-2}
 (B(X)+b)w+(c_5X^3+c_7X^5)w^2
       +(c_6X^3+c_7X^4)w^3+c_7X^3w^4.
\end{equation}
Indeed \(T/(1+TX)=P_X+R_X\), where
\(R_X=\sum_{j=4}^7X^{j-1}T^j\pmod{T^8}\).
The ordinary character on \(U^4\) acts on
\(wR_X/(1+wP_X)\); taking its constant-term pairing with \(C(T)\)
gives \eqref{rev-odd-eq-7-2}, including the Fourier kernel.

Take \(x=z^{-1}\), so \(B(x)=b\). The translated centre is
\(X_0=x+Dp^3\). At \(X=X_0,\ w=z^2t\), the singular terms in
\eqref{rev-odd-eq-7-2} are \(\sqrt{c_7}\,p^{-1}t+c_7p^{-2}t^2\), an exact
Artin--Schreier coboundary. All other coefficients have positive
\(p\)-valuation. The three coefficients of \(wP_{X_0}\) specialize
to \(0,0,t\). Hence the integrand divided by its value at \(X_0\)
extends lisse on the affine \(t\)-line over the trait and has special
fiber \(Q(t)\).

To recover the value at the translated centre, take \(X=x,w=Dp^3\)
in \eqref{rev-odd-eq-7-2}. Its nonpositive part is \(c_7D^2 z^{-2}+c_5D^2\).
Write \(s=D/p\). Dividing the unit \(1+wP_x\) by \(1+sT^3\)
gives an integral unit with specialization \(1+D^2T^5\): the other
terms have coefficients \(Dp^3,Dp,D^2p^2,D^3p\) at degrees
\(1,2,4,7\). Its scalar value cancels the constant \(\Psi(c_5D^2)\).
The resulting multiplier at the new centre is
\[
 Q(s)\AS_\Psi((c_7/c_6)z^{-1})=Q(s)^{-1},
 \qquad Q(s)^2=\AS_\Psi(c_6s^2).
\]

Apply Lemma~\ref{lem:scalar-four-specialization} over \(k[[p]]\)
to the extended quotient. The resulting injection is equivariant
for the whole Weil group, which identifies with \(W_K\) by pure
inseparability. Here \(7<3\cdot3\), so Lemma~\ref{lem:stationary-witt-line}
applies with \(n=3\) and coefficient \(c_6\). This gives the
arithmetic line of eigenvalue \(-\sqrt q\,G\) times the computed
central value inside \(H_\chi|_{W_K}\). The extension
\(K/B\) is separable of degree six because \(c_6\ne0\).
Frobenius reciprocity proves \eqref{rev-odd-eq-7-1}: the nonzero induced map
has source of dimension six and target irreducible on inertia of the
same dimension. By transitivity, induction first to the tame
cubic subfield specifies the rank-two representation there with
the same arithmetic character.
\end{proof}

\subsubsection{Cartier correction and the two field norms}\label{rev-odd-cartier-norms}

\begin{proposition}[The adjacent pair of Swan conductors fifteen and seven]\label{rev-odd-cartier-norms-result}
At quartic Swan fifteen and scalar Swan seven the centred Tate integral, with its arithmetic character, satisfies \eqref{rev-odd-eq-6-1}.
\end{proposition}
\begin{proof}

For \((s,m)=(15,7)\), assume first \(c_7c_6\ne0\);
\S\ref{rev-odd-interpolation} then gives every scalar of Swan seven. In the odd Fourier case put \(b=\lambda u^{-11}\), \(E=k((u))\), \(T=T(u)\)
of valuation four, \(x=1/T\), \(\beta=bx\), and
\(\theta=\xi_{\rm odd}\AS_\Psi(-\beta)\).
Throughout this proof, every ordinary pairing uses
\(\omega=db/b\) or its indicated pullback. The arithmetic epsilon
formula of \S\ref{rev-odd-notation} uses \(dx_B=d(1/b)=b^{-1}\omega\) in characteristic two.
Write \(M=EK\), and set
\[
 F_0=\beta+C(z)=\beta+b/z,\qquad
 \eta_0=\chi_z\AS_\Psi(C(z))\kappa.
\]
At the unitary centre positive Tate scalings disappear from the phases;
the equal conductors restore the spectral factors.

Put \(A=c_6/c_7\), \(B_2=c_5/c_7\),
\(X=(b/c_7)^{1/3}\) with leading term \(z^{-2}\) in \(K\), and
\(N=E(X)\). Then \(N/E\) is totally tamely ramified cubic and
\(M/K\) totally tamely ramified of degree eleven. The quadratic
extension \(M/N\) is given by
\[
 y^2+y=r=a^2X+\gamma,\qquad a=A^{-1},\quad
 \gamma=1+B_2/A^2.
\]
Indeed \(X=z^{-2}(1+Az+(B_2+A^2)z^2+O(z^3))\).
Substituting \(1/(Az)\) gives the asserted equation modulo
\(z k[[z]]\), on which Artin--Schreier is bijective.
The quadratic break over \(N\) is eleven, so its different is
twelve. The different of \(M/E\) is sixteen.
The restricted characters \(\theta_M,\eta_{0,M}\) have Swans
\(79,66\), respectively: the tame cubic takes fifteen to forty-five
and the quadratic index transfer takes forty-five to \(2\cdot45-11\).
On \(K\), the ordinary character of \(\chi_z\AS(C(z))\)
has Swan six, since the seventh coefficient cancels and the sixth
survives. The tame degree eleven multiplies this Swan by eleven.
The product has odd Swan 79 and its Tate ordinary cutoff is \(U_M^{40}\).

On \(U_E^8\) the character \(\theta\) has ordinary differential
\(\beta\omega\). This follows by combining the ordinary law for
\(\xi_{\rm odd}\) with \(\beta\,d\log(1+h)\) and integrating
by parts, using \(d\beta+\beta\,dT/T=x\,db\).
Write \(\beta=p_0^2+Xq_0^2\) in \(N\); \(X\) is a 2-basis since
its pole order eleven is odd. Put \(g=\sqrt\gamma\) and
\[
 K_0=(g+1+y)p_0+aXq_0 .
\]
For \(h\in\pp_M^{40}\) write \(h=U+Vy\) with \(U,V\in N\).
Then \(v_N(U)\ge20,\ v_N(V)\ge26\), and
\[
 N_{M/N}(1+h)=1+V+U^2+UV+rV^2.
\]
In the cubic norm to \(E\) only the trace of the nonconstant part
survives the pairing with \(\beta\); every quadratic term has
\(N\)-valuation at least 52, exceeding 45. The term \(UV\) also has
valuation greater than 45. Under the absolute residue trace the
Cartier coefficients of \(\beta\omega\) and \(r\beta\omega\)
relative to \(\omega=dX/X\) are \(p_0\) and \(gp_0+aXq_0\).
Since \(\Tr_{M/N}y=\Tr_{M/N}y^2=1\),
the correction from \(U^2+rV^2\) is precisely the linear pairing
with \(K_0 h\omega\). The norm lies in \(U_E^8\) by these same bounds.
For \(\eta_{0,M}\) the ordinary coefficient on \(U_M^{34}\) is
\(b/z\) relative to \(\omega\): taking the tame norm to \(K\) gives
an element of \(U_K^4\), and quadratic norm terms are of depth at
least seven over \(K\). On this subgroup the two ordinary differentials
of \(\chi_z\AS(C(z))\) add to \(db/z\), and
\(\kappa\) is trivial there. Thus the coefficient for the product
on \(U_M^{40}\) is \(F_0+K_0\).

To replace that coefficient by \(F_0\) in the Tate value, put \(\delta=K_0/F_0\).
Since \(v_N(\beta)=-45\) and \(v_N(X)=-11\), parity in
\(\beta=p_0^2+Xq_0^2\) gives
\(v_N(p_0)\ge-22,\ v_N(q_0)\ge-17\). Hence
\(v_M(K_0)\ge-56\) and \(v_M(\delta)\ge34\).
The trace of \(\delta\) to \(E\) has depth at least eight by the
different; its third and higher norm coefficients have depth at least
seventeen. In the second coefficient only
\(\Tr_{N/E}N_{M/N}\delta\) survives, since the trace
of \(\delta\) to \(N\) has depth at least 23. Consequently the
linear factors in \((\theta_M\eta_{0,M})(1+\delta)\) give exactly the
additive change \(\Psi\Res_M K_0\omega\).
The remaining sign is
\[
 \Psi\Res_N
   \frac{N_{M/N}K_0}{\beta\,N_{M/N}(1+T/z)}\,\omega
 =\Psi\Res_N \frac{N_{M/N}K_0}{\beta}\,\omega .
\]
Indeed \(T/z\) has \(M\)-depth thirteen, so its trace to \(N\)
has depth at least twelve and its norm has depth thirteen.
The numerator after division by \(\beta\) has valuation at least
\(-11\) over \(N\).

This last sign is one. A direct quadratic norm gives
\[
 \frac{N_{M/N}K_0}{\beta}=a^2X+
             g\frac{p_0^2}{\beta}+aX\frac{p_0q_0}{\beta}.
\]
After multiplication by \(\omega\), the first term is exact.
The second is \(g\,d\log(X\beta)\), whose residue is zero since
\(v_N(X\beta)=-56\). To treat the last term, decompose
\(\beta=p_E^2+bq_E^2\) in \(E\). Then \(p_0=p_E\) and
\(q_0=\sqrt{c_7}\,Xq_E\). The differential
\(p_0q_0\,dX/\beta\) is an \(E\)-differential times \(X^{-1}\),
whose cubic trace is zero. Trace-residue compatibility proves the claim.
Thus the Tate value at \(F_0\) is exact, including the effect of the two
Cartier terms in the coefficient.

Put \(S=N_{E/F}(1+\beta/C(T))\). The nominal coefficient has norms
\begin{equation}\label{rev-odd-eq-8-1}
 U=N_{M/E}(F_0/\beta)=(T^7/c_7)(\beta+C(T)),\qquad
 N_{M/K}(F_0)=\lambda^{-4}b^{15}J\,S,
\end{equation}
where, with \(t_4=[u^4]T\),
\(J/t_4^{-11}\in U_K^7\) and
\(\chi_z(J)=\psi_F(\Tr_{E/F}\beta)\).
For the first identity take the product of \(1+T/z\) over the six
roots of the sextic defining \(K\). For the second write
\(T(u)-z=H(z,u)P(z,u)\) by Weierstrass preparation, \(P\) monic
quartic, and \(T(u)=u^4S_1(u)\). Interchange the products over
\(P(z,u)=0\) and \(u^{11}=v\), with \(v=\lambda/b\).
The unit correction in the norm is
\[
 J(z,v)=H(z,0)^{-11}\prod_{u^{11}=v} H(z,u)/S_1(u).
\]
Its two restrictions at \(z=0\) and \(v=0\) equal \(t_4^{-11}\).
The coefficient of \(zv\) after removing this constant is
\([u^{11}](1/T(u))\): the logarithmic derivative of \(H\) at \(z=0\)
is \(1/T(u)+P_z(0,u)/u^4\), and the last summand has only negative
degrees. The sum over the eleven roots selects the degree-eleven
coefficient. Since \(v=\lambda/b\) has \(z\)-order six, the
ordinary \(c_7\)-pairing yields
\(\Psi(\lambda[u^{11}](1/T(u)))\). This equals
\(\psi_F(\Tr_{E/F}\beta)\) by trace-residue
compatibility: \(\Res_E\beta\,dT/T
 =\Res_E x\,db\). The determinant products include
algebraic multiplicities for inseparable quartic embeddings.

The induction constant for \(M/E\) with \(d(1/b)\) is one.
The tame cubic constant occurs squared and its square is the
permutation determinant at \(-1=1\). For the quadratic step take
a parameter \(n\) of \(N\) with \(b\) a constant times \(n^{-33}\)
and \(X\) a constant times \(n^{-11}\). The quadratic character is
\(\AS(a^2X+\gamma)\). The odd-conductor Tate formula
with \(dn/n\) gives \(\Psi(\gamma)\); scaling the differential by
\(1/b\) contributes another \(\Psi(\gamma)\).
Both the Haar normalization and this unramified quadratic value enter
the resulting constant.

We use the central Tate formula and \eqref{rev-odd-eq-8-1} in the scalar convolution identity. Relative to
\(d(1/b)\) the nominal critical element is \(b F_0\), of
\(M\)-valuation \(-156\). For the denominator \(A_R^6\) it is
\(b\beta\) over \(E\), giving the quotient \(\theta(U)^{-1}\).
Its additive denominator is a sixth power of a sign. The numerator
additive value \(\Psi\Res_M F_0\omega\) is one:
the \(\beta\)-trace is zero in degree six and \(C(z)\omega=db/z\)
has zero residue. The tame induction constants for \(E/B\) cancel.
The unramified Gaussian in \eqref{rev-odd-eq-7-1} therefore contributes \(G^{156}\)
to the unitary factor. The other character from \(K\) is evaluated at
\[
 N_{M/K}(bF_0)=\lambda^{-4}b^{26}J S.
\]
Here \(S\in U_K^4\) when evaluated in the variable \(z\).
Write \(E_\chi=\eps(1/2,\chi,\psi_F)=\chi(C(T))^{-1}\),
by the odd-conductor Tate formula. Because \(b=zC(z)\) and
\(\chi(z)=1\), the scalar value on \(b^{26}\) combines with
\(E_\chi^{-22}\) from \S\ref{rev-odd-notation} to give \(E_\chi^4\).
The value on \(J\) gives the required additive factor and the
value on \(S\) gives \(\chi(S)^{-1}\).
The two Artin--Schreier contributions from \(\theta\) and \(\eta_0\)
multiply to one: their value at \(F_0\) is
\(\Psi\Res_M dF_0=1\), and their extra values at
\(\beta\) and \(b\) are trivial by exactness and
\(\Res_K db/z=0\).

Finally \(\kappa\) kills \(J\) and \(S\), including the residue-unit
constant of \(J\). Its squared value at \(b\) is
\(\Psi(1)\) by \eqref{rev-odd-eq-7-1} and
\([z](b z^6/c_7)=c_6/c_7\). The Gaussian satisfies
\(G^4=\Psi(1)\) by Lemma~\ref{lem:stationary-witt-line}.
It follows that \(G^{156}\kappa(b)^{-26}=1\).
The remaining determinant factors in the scalar convolution identity give
\(\xi_{\rm odd}(T)^7\xi_{\rm odd}(c_7)^{-1}\), since the
permutation determinant of the odd tame induction is trivial on
residue units. With \(U\) from \eqref{rev-odd-eq-8-1} the final answer is
\[
 \eps(1/2,\Sigma\chi,\psi_F)
  =\xi_{\rm odd}(\beta+C(T))^{-1}\,
     \psi_F(\Tr_{E/F}\beta)\,
     \chi(S)^{-1} E_\chi^4 .
\]
This is \eqref{eq:odd-high-scalar}, hence gives exactly \eqref{rev-odd-eq-6-1}.
The equal Swans are 28, the determinants agree, and the known tame
variation restores the characters and all spectral and additive
normalizations. \S\ref{rev-odd-interpolation} gives the comparison also at \(c_6=0\).
\end{proof}

\subsubsection{The two lowest trace digits in the tame tensor algebra}\label{rev-odd-tame-digits}

\begin{proposition}[Scalar Swan seven across the remaining adjacent breaks]\label{rev-odd-tame-digits-result}
For scalar Swan seven and quartic Swan \(17,19,21,23\), the arithmetic factors satisfy \eqref{eq:odd-high-scalar}.
\end{proposition}
\begin{proof}

Here the scalar Swan is seven and \(e=s_\Sigma-4\) is one of
\(13,15,17,19\). For the four values of \(e\), put \(N=E\otimes_B B(X)\) locally at infinity, where \(X^3=b/c_7\);
in this notation \(B(X)\) denotes the completed cubic extension.
Put \(M=E\otimes_B K\). We use algebra norms and sums of residues on
these finite étale algebras. Write \(g_0=\gcd(3,e)\).
On a component use valuations scaled so that
\[
 v_N(u)=3,\quad v_N(X)=-e,\quad v_M|_N=2v_N,\quad v_M(z)=e.
\]
The value group on each component in this convention is
\(g_0\mathbf Z\). When \(3\mid e\) the cubic algebra over \(E\)
is unramified: the constant roots in the three embeddings form a finite
étale residue algebra. Its component residue degrees add to three.
Thus the computations with the cubic trace below also give the
arithmetic answer over residue fields lacking the cube roots of unity.

We use the same \(y^2+y=a^2X+\gamma\), \(\beta,F_0,K_0,\delta\) as in
\S\ref{rev-odd-cartier-norms}. The respective conductor indices in scaled values are
\(5e+24\) for \(\theta_M\) and \(6e\) for \(\eta_{0,M}\).
The first is larger. In ordinary integer valuations on each component
the first index is \((5e+24)/g_0\), which is odd. The same norm
calculation gives ordinary coefficient \(F_0+K_0\) relative to
\(\omega=db/b\). In fact, on the ordinary subgroup of scaled depth
\(H=(5e+24+g_0)/2\), writing an increment as \(U+Vy\) gives
\(v_N(U)\ge H/2\) and \(v_N(V)\ge(H+e)/2\). Hence
\(v_N(UV)>3(e+4)\); higher terms from the cubic norm are beyond
the same bound. The two square terms give the two Cartier coefficients
of \S\ref{rev-odd-cartier-norms}. Also \(H>3e\), so the ordinary character from \(K\) restricts
there with coefficient \(b/z\).

For the change to \(F_0\), write \(\beta=p_E^2+bq_E^2\) in \(E\)
and put \(P=p_E/\beta,\ Q_1=q_E/\beta\).
Then \(v_E(P)\ge(e+5)/2\), \(v_E(Q_1)=e+2\), and
\begin{equation}\label{rev-odd-eq-9-1}
 \delta=\sum_{j\ge0} z^{-j}
 \bigl((\sqrt\gamma+1+y)P T^j
      +a\sqrt{c_7}\,X^2Q_1T^j\bigr).
\end{equation}
Its scaled \(M\)-valuation is at least \(2e+12\).
In the norm to \(E\), the trace of \(\delta\) is in
\(U_E^{(e+5)/2}-1\): the trace to \(N\) has valuation at least
\((3e+12)/2\) by reading the coefficient of \(y\). Twice its
integral valuation is strictly greater than \(3(e+4)\).
The third and higher terms of the norm to \(E\) have valuation
at least \(e+6\). Thus the only additional term seen by \(\theta\)
beyond the trace is \(\Tr_{N/E}N_{M/N}\delta\).

The character from \(K\) contributes only its linear value at this \(\delta\). Here the argument can lie below
its ordinary cutoff on \(M\). Take the norm to \(K\) over all
\(u^e=\lambda/b\). The two multipliers of \(P T^j,Q_1T^j\)
in \eqref{rev-odd-eq-9-1}, before \(z^{-j}\), have \(K\)-valuations \(-1,-4\).
For \(V\in E\) of \(u\)-depth \(d\), the sum over the \(e\) roots
retains only degrees divisible by \(e\). Its \(K\)-valuation is
at least \(6\lceil d/e\rceil\).
Consequently the least lower bounds for the linear terms in the two
columns, over \(j\ge0\), are respectively \((4,6),(4,5),(4,5),(4,4)\)
for \(e=13,15,17,19\).

For the second elementary norm coefficient
the corresponding bounds for two terms with total index \(l\) are
\[
 6\lceil(d+4l)/e\rceil+w-l,\qquad
 (d,w)=(e+5,-2),\ ((3e+9)/2,-5),\ (2e+4,-8).
\]
These hold also for two equal inputs by symmetry of the elementary
coefficient over the roots. The only bounds at most six occur for the
mixed pair at \(e=17,19\), \(l=1\). These finite checks follow also
by inspecting \(0\le j,l<e\), since adding \(e\) increases each
bound by \(24-e>0\). At \(l=1\) the two cross terms have identical
trace of the product (one factor of \(T\) in each product), so cancel
in characteristic two. Their products of traces have valuation at
least eight. Higher elementary terms have \(K\)-valuation at least
\(\lceil3(2e+12)/e\rceil>6\).
Thus \(N_{M/K}(1+\delta)\in U_K^4\) and its quadratic and higher
terms are invisible to \(\eta_0\) of Swan six. This retains the
entire individual field character even when a component is below cutoff.

After this linear cancellation, the remaining stationary correction is
\begin{equation}\label{rev-odd-eq-9-2}
 \mathfrak d=\Psi\Res_N
       \frac{N_{M/N}K_0}{\beta\,N_{M/N}(1+T/z)}\,\omega.
\end{equation}
Put \(d_0=24-e>0\).
The two conjugates of \(1/z\) in the quadratic extension have sum
\(A+O(X^{-1})\) and product \(X+O(1)\), with \(A=c_6/c_7\).
This follows from \(y=1/(Az)+O(z)\) and the expansion for \(X\)
in \S\ref{rev-odd-cartier-norms}. Through scaled depth \(e\) the denominator in \eqref{rev-odd-eq-9-2}
is therefore \(1+A T+X T^2\); the omitted terms have depths at least
\(12+e\) and 24. Expand its inverse in monomials
\((AT)^i(XT^2)^j\) of depths \(12i+d_0 j\).
The numerator times \(\omega\) is the sum
\[
 a^2X\omega +\sqrt\gamma\,d\log(X\beta)
     +\frac{a}{\sqrt{c_7}}X^{-1}\frac{p_Eq_E}{\beta}\,db .
\]
The middle differential is integral in logarithmic coordinates and its
residue is zero on every component, since \((4e+12)/g_0\) is even.

For the first term only \(j\equiv2\pmod3\) survives cubic trace, and
\(12i+d_0j\le e\) is necessary. The sole possibility over the four
values of \(e\) is \((i,j)=(0,2)\) at \(e=17,19\). Its residue
vanishes since \(bT^4\) has zero constant coefficient in \(u\) for
odd \(e\). For the last term one needs \(j\equiv1\pmod3\) and
\(12i+d_0j\le(e-3)/2\); only \((0,1)\) at \(e=17,19\) remains.
In particular \(\mathfrak d=1\) for \(e=13,15\).
For \(e=17,19\) the sign is
\[
 \mathfrak d=\Psi\!\left(\frac{a}{\sqrt{c_7}}
               \Res_E p_Eq_ET^3\omega\right).
\]
It equals \(\kappa(S)\), where \(S=N_{E/F}(1+\beta/C(T))\).
Indeed \(\beta/C(T)\) has \(E\)-valuation seven or five, so \(S\)
has depth at least two and its degree-two digit comes entirely from
the trace. It is \(c_7^{-1}[T^{-5}]\Tr_{E/F}\beta\).
The square law for \(\kappa\) therefore gives exponent
\( (a^2/c_7)\Res_E bT^4\,dT/T\).
Here \(dT/T=(p_E^2/\beta)\omega\). Squaring the constant coefficient
in the displayed formula for \(\mathfrak d\) preserves its absolute
trace, and
\[
 (p_Eq_ET^3)^2+p_E^2T^5=p_E^4T^6/b
\]
has zero \(\omega\)-residue by parity in \(u\). This proves equality.
For \(e=13,15\) one has \(S\in U_F^3\), so again
\(\mathfrak d=\kappa(S)\).

To finish, the two norms \eqref{rev-odd-eq-8-1} have unchanged first expression and
second expression \(\lambda^{-4}b^{e+4}J S\); in its proof use
\(u^e=\lambda/b\) and \([u^e](1/T)\) in place of eleven.
The induction-constant exponent is unchanged after replacing the quadratic break by \(e/g_0\) and the pole of \(b\) by the odd integer \(3e/g_0\); hence the quadratic induction constants remain one.
When \(3\mid e\), the unramified component induction constants from
\(N/E\) occur squared and the three residue degrees are counted with
multiplicity. The aggregate exponent of the inverse unramified Gaussian
is \(12e+24\), since \(v_M(bF_0)=-12e-24\) in scaled valuations:
when \(g_0=3\), sum the valuations times the residue degrees.
Thus its unitary phase is \(G^{12e+24}=\Psi(1)\).
The scalar value at \(N_{M/K}(bF_0)=\lambda^{-4}b^{2e+4}JS\)
combines with \(E_\chi^{-2e}\) to give \(E_\chi^4\) and the two
character values of \S\ref{rev-odd-cartier-norms}. The correction \(\kappa(b)^{-(2e+4)}\)
cancels \(G^{12e+24}\); the remaining \(\kappa(S)^{-1}\) cancels
\eqref{rev-odd-eq-9-2}. The Artin--Schreier and determinant calculations of \S\ref{rev-odd-cartier-norms} are
unchanged. This proves \eqref{eq:odd-high-scalar} at all four quartic Swans,
including every scalar of Swan seven by \S\ref{rev-odd-interpolation}.
\end{proof}

\subsubsection{Odd scalar Swan and wild Fourier induction}\label{rev-odd-wild-fourier}

Let \(m=2n+1\ge7\), \(r=2n\), \(c=c_m\), and take a normalized
scalar \(\chi\) with \(c_{2n}\ne0\). Define
\[
 \begin{gathered}
 C(z)=\sum_{j=n+1}^{2n+1}c_jz^{-j},\qquad b=zC(z),\qquad K=k((z)),\\
 Q(t)=\chi^{-1}(1+tT^n),\qquad
 G=q^{-1/2}\sum_{t\in k}Q(t),\qquad a=c/c_{2n}.
 \end{gathered}
\]

Write \(\chi_z\) for \(\chi\) with \(z\) in place of \(T\).
Put \(\kappa=1\) for even \(n\). For odd \(n\) use
\(p^2=z\), \(D=\sqrt c/c_{2n}\), and
\(\kappa=Q(D/p)^{-1}\), descended along Frobenius as in \S\ref{rev-odd-stationary-chart}.

\begin{proposition}[The wild scalar Fourier character]\label{rev-odd-wild-fourier-result}
The unnormalized local Fourier transform of \(\chi\) is induced
from the following arithmetic character of \(K^\times\):
\begin{equation}\label{rev-odd-eq-11-1}
 \unr_K(-\sqrt q\,G^{(-1)^{n+1}})\,
    \chi_z\AS(C(z))\kappa .
\end{equation}
If \(n\) is even, the quartic scalar comparison holds for every
scalar character of Swan conductor \(2n+1\).
\end{proposition}
\begin{proof}

For the comparison we may assume \(c_{2n}\ne0\) by
Lemma~\ref{rev-odd-interpolation-result}. The induction formula
itself is asserted under this hypothesis.
The separable extension \(K/B\) has degree \(r\) and different
exponent \(r\), by differentiating \(1/b\) at \(z\).
For odd \(n\), \(\kappa^2=\AS(a/z)\).
In either case the unitary inducing character without its unramified
Gaussian has Swan \(r\). On \(U_K^{n+1}\) its ordinary differential
is \(db/z\): the two leading scalar differentials add to
\(C(z)dz/z+dC(z)\), whose coefficient of $z^{-2n}dz/z$ is $c_{2n}\ne0$.

To prove \eqref{rev-odd-eq-11-1} we use the chart of
\S\ref{rev-odd-stationary-chart}, truncating
\(P_X=T+XT^2+\cdots+X^{n-1}T^n\) at degree \(n\). In the high
ordinary part put \(R_X=\sum_{j=n+1}^{2n+1}X^{j-1}T^j\).
The ratio of linear units at \(X+w\) and \(X\) is
\((1+wP_X)(1+wR_X/(1+wP_X))\) modulo \(T^{2n+2}\).
Including the Fourier kernel, the Artin--Schreier parameter from
the second factor is
\[
 bw+\sum_{i=1}^{n+1}w^i
       \sum_{j=n+i}^{2n+1}\binom{j-n-1}{i-1}c_jX^{j-i}.
\]
Indeed a term of \(R_XP_X^{i-1}\) has one degree at least \(n+1\)
followed by \(i-1\) positive degrees. Their sum is at most \(2n+1\),
so each of the latter degrees is automatically at most \(n\).
At \(x=z^{-1}\) the linear term cancels. For \(w=z^{n-1}t\)
terms with \(i\ge3\) have \(z\)-order at least \((i-2)n-1>0\).
For even \(n\) the leading quadratic coefficient vanishes and
the \(j=2n\) term gives \(\Psi(c_{2n}t^2)=Q(t)^2\).
The first factor contributes \(Q(t)\) on the special fibre.
Their product is \(Q(t)^3=Q(t)^{-1}\).

For odd \(n\ge3\), take centre \(X_0=x+Dp^{2n-3}\) and
\(w=z^{n-1}t\). The extra linear term from \(b(X_0)-b(x)\) and
the highest quadratic term give
\(\sqrt c\,p^{-1}t+c p^{-2}t^2\).
Their sum is an Artin--Schreier coboundary. Indeed
\(X_0/x=1+Dp^{2n-1}\). In the linear coefficient the first
variation comes from \(c_{2n}X^{2n-1}\), and the terms of variation
order at least two have \(p\)-order at least \(2n-4\) after
multiplication by \(w\). The quadratic term at \(j=2n\) vanishes,
and all remaining coefficients have positive valuation.
The special fiber is \(Q(t)\). To compare the new centre with \(x\),
substitute \(w=Dp^{2n-3}\) at \(x\). The only nonpositive terms in
the high part are \(c D^2 z^{-2}+c_{2n-1}D^2\); cubic and higher
terms have \(p\)-order at least
\(3(2n-1)-4n-2=2n-5>0\).
In the low part divide \(1+wP_x\) by \(1+(D/p)T^n\).
The quotient is integral and specializes to \(1+D^2T^{2n-1}\):
the lower linear terms have positive valuation and the sole surviving
product comes from degrees \(n-1,n\). The resulting residue value
cancels the constant high term. The centre factor is precisely
\(Q(D/p)\AS(a/z)=Q(D/p)^{-1}\).
Since \(2n+1<3n\), Lemma~\ref{lem:stationary-witt-line}
applies with coefficient \(c_{2n}\). For even \(n\) the
special fibre is \(Q^{-1}\), for odd \(n\) it is \(Q\).
The common component argument therefore gives precisely
\(-\sqrt q\,G^{(-1)^{n+1}}\) on the residue cohomology.
Restoring the centre and inducing as in
Lemma~\ref{rev-odd-stationary-chart-result} gives
\eqref{rev-odd-eq-11-1}, since the extension degree and
the irreducible Fourier rank are both \(2n\).

For the induction constants write \(r=d l\), with \(d\) a power of two and \(l\) odd.
The degree-\(l\) tame subfield is obtained by taking the \(l\)-th root
of \(b/c\) with leading term \(z^{-d}\). Over it the purely wild
degree-\(d\) extension has different \(d\). The augmentation of its
permutation representation has no wild invariants because wild inertia
is transitive (the number of its orbits divides both \(d\) and the
odd tame inertia index). Its Swan is \(d-(d-1)=1\) by the conductor
of the permutation representation. Each irreducible summand on
inertia has positive integral Swan. Indeed, pass to a finite
unramified extension whose Frobenius acts trivially in the
permutation image. Each such summand is then a Weil representation,
with unchanged upper numbering. Thus the augmentation is irreducible
on inertia. Its constituents on wild inertia form a single orbit,
each with multiplicity one by Clifford theory since the stabilizer
modulo wild inertia is cyclic and the constituent extends to it.
Their common dimension is a power of two dividing \(d-1\), hence one.
Pass to the image on the \(d\) points. The wild image is
abelian by the decomposition into lines, hence regular by
transitivity and faithfulness of this image. All its nontrivial
characters occur, and they form one orbit. Since some have
order two, they all do, so this group is elementary abelian.

The Weil group
permutes the points by affine transformations of this group. In its
basis of linear characters the stabilizer of a nonzero label acts on
its line by signs, the values on the translations. Thus the augmentation
is induction of a quadratic character from a totally tame field of degree
\(d-1\). That character has Swan one by the tame conductor formula.
For \(d=2\) this simply says the degree-two permutation augmentation
is its quadratic character.

After any odd tame base change involved here, this description remains
a direct sum of tame inductions of trivial or quadratic characters.
In each tame component choose a uniformizer in which \(b\) is a
constant times a negative odd power. This can be done compatibly in tame
towers by taking roots of principal units of odd order. In such a
parameter the restricted Swan-one quadratic label has the form
\(\AS(c'v^{-j}+c_0)\), \(j\) odd, since the maps on
uniformizers in the tame tower can be chosen monomial. An integral
positive-power term is absorbed by Artin--Schreier. Write
\(b=b_0v^{-t}\), \(t\) odd, and use the residue character
\(\Psi'\) obtained by trace on this component. For
\(db/b=dv/v\) the Tate coefficient is \(c'v^{-j}\).
Its additive value is one and the quadratic character on it
is \(\Psi'(c_0)\), by taking the residue against
\(d\log(c'v^{-j})\). Changing to \(d(1/b)\) evaluates the
same character at \(b^{-1}\), giving \(\Psi'(c_0)\) again.
Thus the root number is one on each component. In descending
through the tame fields, the order of \(d(1/b)\) is \(t-1\),
even. Hence the unramified induction constant is one,
and the odd tame constant is one by
Lemma~\ref{lem:odd-tame-constant} and its unramified
permutation determinant.
This proves that the required permutation induction constants for
\(M=E\otimes_B K\) over \(E\) are one, including any residue
orbits. The resulting quadratic-character formula is independent of whether the resolvent splits.

We record the common Tate calculation for both parities when
\(2m<s_\Sigma<4m\). Set \(e=s_\Sigma-4\), \(b=\lambda u^{-e}\),
\(\omega=db/b\), \(\theta=\xi_{\rm FT}\),
\(\eta_0=\chi_z\AS(C(z))\kappa\), and
\[
 F_0=\beta+b/z,\qquad S_0=N_{E/F}(1+\beta/C(T)).
\]
Identify the \(T\) and \(z\) variables in \(S_0\). As \(e<4r\),
\(T/z\) has positive valuation on every component of \(M\).
Taking the product of \(1+T/z\) over the roots of the polynomial
in \(z^{-1}\) given by \(b=zC(z)\) yields
\[
 U=N_{M/E}(F_0/\beta)=(T^m/c)(\beta+C(T)).
\]
Since \(bF_0=(b^2/z)(1+z/T)\), applying
Lemma~\ref{lem:scalar-four-weierstrass-norm} with \(v=\lambda/b\)
gives
\[
 N_{M/K}(bF_0)=\lambda^{-4}b^{2e+4}J_{\rm norm}S_0,
 \qquad J_{\rm norm}=J_e(z,\lambda/b).
\]
The order of \(v\) in \(K\) is \(r\), so
\(J_{\rm norm}/([u^4]T)^{-e}\in U_K^m\). In particular
\(\kappa(J_{\rm norm})=1\), and
\[
 \chi_z(J_{\rm norm})=\Psi(\lambda[u^e](1/T))
    =\Psi\Res_E(db/T)=\psi_F(\Tr_{E/F}\beta).
\]
The use of the finite-free norm here includes inseparable \(E/F\).

Suppose the product of the restrictions of \(\theta,\eta_0\)
has odd Swan on each component and coefficient \(F_0(1+\delta)\)
relative to \(\omega\), with \(\delta\) of positive valuation.
Write \(\mathcal L\) for the multiplier in the central Tate formula
from this displacement, namely
\[
 \mathcal L=
 \frac{\Psi\Res_M(F_0\delta\,\omega)}
 {\theta(N_{M/E}(1+\delta))\,\eta_0(N_{M/K}(1+\delta))}.
\]
Here and below residues on a product are summed with residue traces.
For \(dx_B=b^{-1}\omega\) the elements before displacement are
\(bF_0\) and \(b\beta\) in the numerator and denominator of
\eqref{eq:fourier-convolution-factor}. There is no middle sum.
The additive terms cancel since \(\Tr_{M/E}\beta=r\beta\) and
\(C(z)\omega=db/z\) has zero residue. The two Artin--Schreier
characters evaluated at \(U\) and \(N_{M/K}(bF_0)\) multiply to one,
by taking residues of
\[
 \beta\,d\log(F_0/\beta)+C(z)\,d\log(bF_0)
     =dF_0+d\beta+db/z .
\]
The determinant factors contribute
\(\xi_{\rm odd}(T)^m\xi_{\rm odd}(c)^{-1}\) after removing
the powers of \(q\), hence combine with \(\xi_{\rm odd}(U)^{-1}\)
to give \(\xi_{\rm odd}(\beta+C(T))^{-1}\).
As in \S\ref{rev-odd-even-scalar}, the total exponent of \(q\)
is \(4-er-4m+rs_\Sigma=0\) and \(\nu_\Sigma^{4m}=1\).
The odd Swan Tate formula gives
\(E_\chi=\eps_F(1/2,\chi,\psi_F)=\chi_z(b)^{-1}\),
so \(\chi_z(b)^{-(2e+4)}E_\chi^{-2e}=E_\chi^4\).
The norm to \(K\) has valuation \(-r(2e+4)\), including residue
multiplicities. Thus the ratio of the Weil factor to the right side
of \eqref{eq:odd-high-scalar} at \(1/2\) is
\[
 \mathcal L\,\kappa(S_0)^{-1}
   \bigl(-G^{(-1)^{n+1}}\bigr)^{r(2e+4)}\kappa(b)^{-(2e+4)} .
\]

We now prove the comparison for \(n\) even. Theorem~\ref{thm:odd-high-scalar-comparison}
treats \(s_\Sigma<2m\). For \(4m<s_\Sigma\) use
\eqref{eq:tame-pullback} and
Theorem~\ref{thm:odd-standard-comparison} on the twisted type.
Indeed its coefficient is \(\beta+C\) on the same field and
its label is \(\xi_{\rm odd}(\chi\circ N_{E/F})\) by the
determinant calculation of Lemma~\ref{lem:odd-scalar-gj}.
It remains to treat \(2m<s_\Sigma<4m\), that is,
\(2r-1\le e=s_\Sigma-4<4r\).
Since \(4\mid r\), the unramified Gaussian in \eqref{rev-odd-eq-11-1} is \(-\sqrt q\,G^{-1}\).
The exact ordinary coefficient on every component is \(F_0=\beta+C(z)\). Put \(g=\gcd(e,r)\) (odd). We use scaled valuations
\(v_M(u)=r,\ v_M(z)=e\), so each component has value group
\(g\mathbf Z\). Its ramification indices over \(E,K\) are
\(r/g,e/g\), and its different over \(E\) is \((r+e)/g-1\)
by transitivity using the tame base change over \(K\). Its two Swans
are \(((r-1)e+4r)/g\) and \(re/g\). Equivalently, restriction to a subgroup past the last break transfers \(s_\Sigma\) to
\((r s_\Sigma-e)/g\). That last break is at most one over \(B\):
the augmentation over the tame subfield has Swan one and is
faithful on the finite permutation image. Thus no later
group moves a point, also after passage down the tame tower.
Equivalently the index transfer over \(E\) is already linear before
the source character of Swan \(e+4\).

Write an element of the full tensor algebra as
\(h=\sum_{j=0}^{r-1}h_j z^{-j}\), \(h_j\in E\).
At a common scaled depth \(H\) one has
\(v_E(h_j)\ge\lceil(H+ej)/r\rceil\). To check this when \(g>1\),
extend residue constants for the valuation calculation.
A common lowest weight can occur only at indices
\(j_0+(r/g)i\), and their leading \(u\)-degrees differ by
\((e/g)i\). Across the \(g\) branches the leading coefficients
are multiplied by the \(g\)-th roots of unity to powers \(i\)
as follows from \(u^e=\lambda/b\). The Vandermonde matrix is
invertible since \(g\) is odd. Thus a leading term cannot cancel on
all branches.

Take \(H=((r-1)e+4r+g)/2\). This is the scaled odd
conductor cutoff since \((r-1)e+4r>re\). In the norm to \(E\)
the trace lies at least at the source ordinary cutoff, by the different.
For two summands of \(h\) the cross contribution to the second
elementary coefficient is the trace of their product plus the product
of their traces. The first has depth at least
\(\lfloor(2H+r+e-g)/r\rfloor\ge e+5\), and the product of the traces has depth
at least \(e+5\) as well. For a diagonal term use
\(h_j^2 e_2(z^{-j})\). The elementary coefficients of \(z^{-1}\)
over \(B\), except the last, are constants; the last is \(b/c\).
By weighted homogeneity, \(e_2(z^{-j})\) has valuation over \(E\)
at least zero for \(j<r/2\), and at least \(-e\) for \(j>r/2\).
At \(j=r/2\) it is the square of \(e_2(z^{-r/4})\) and again
integral. At \(j=0\) it is \(\binom r2=0\). Every nonzero
diagonal term thus has valuation at least \((2H+2e)/r>e+4\).
Terms of norm degree at least three have depth at least
\(3H/r>e+4\). The ordinary law of \(\theta\) gives precisely
the linear coefficient \(\beta\). The other coefficient is \(b/z\)
by the tame norm to \(K\) on the ordinary subgroup; this establishes
the claim about \(F_0\), including for inseparable quartic type
fields.

In the common Tate calculation we thus have \(\delta=0\),
\(\mathcal L=1\), and \(\kappa=1\). The Gaussian has exponent
\(r(2e+4)\), divisible by eight, and \(G^8=1\) by
Lemma~\ref{lem:stationary-witt-line}. This gives
\eqref{eq:odd-high-scalar}, and
Lemma~\ref{rev-odd-interpolation-result} restores the
characters with \(c_{2n}=0\).
\end{proof}

\subsubsection{The quadratic resolvent at odd Fourier half-rank}\label{rev-odd-resolvent}

\begin{proposition}[The odd scalar comparison]\label{rev-odd-resolvent-result}
The quartic scalar comparison holds also at scalar Swan \(2n+1\) with \(n\) odd.
\end{proposition}
\begin{proof}

Proposition~\ref{prop:odd-uniform-scalar-three-comparison}
covers \(n=1\). It remains to consider \(m=2n+1\) with odd \(n\ge3\).
As in the preceding proof, Theorem~\ref{thm:odd-high-scalar-comparison}
and the arithmetic isomorphism \eqref{eq:tame-pullback}
leave only \(2m<s_\Sigma<4m\), or
\(4n-1\le e=s_\Sigma-4<8n\).
Assume first \(c_{2n}\ne0\) and put
\(c=c_m\), \(a=c/c_{2n}\), \(A=1/a\). We use the Fourier
induction \eqref{rev-odd-eq-11-1} with \(X=(b/c)^{1/n}\) leading in \(z^{-2}\).
Writing \(B_2=c_{2n-1}/c\), the quadratic equation over the tame
degree-\(n\) field is
\[
 y^2+y=a^2 X+\gamma,\qquad
 \gamma=B_2/A^2+(n-1)/2,\qquad y=1/(Az)+O(z).
\]
Indeed \(X=z^{-2}(1+Az+(B_2+((n-1)/2)A^2)z^2+O(z^3))\).
The positive error is removed uniquely by Artin--Schreier on
\(zk[[z]]\). Put \(N=E\otimes_B B(X)\), with \(B(X)\) completed
at infinity, and \(M=E\otimes_B K\). In components use the tame tensor algebra's
scaled valuation convention, now with \(v_N(u)=n,\ v_N(X)=-e\),
\(v_M(z)=e\), and value group \(g_0\mathbf Z\),
\(g_0=\gcd(n,e)\). Each quadratic break is \(e/g_0\).
The component residue degrees sum to \(g_0\). All traces, elementary
coefficients and norms in the argument are for the entire étale
algebra. In particular the proof applies over the original residue
field when the tame algebra has nontrivial residue orbits.

Write \(\omega=db/b\), \(F_0=\beta+b/z\) and
\[
 T=L^2+bJ^2\quad(L,J\in E),\qquad
 R(z)=N_{M/K}(1+T/z)=1+n_1z+n_2z^2+\cdots .
\]
Indeed \(v_M(T/z)=8n-e>0\). Under the identification of the
scalar parameter with \(z\), we have
\(\kappa(R)=\kappa(S_0)\) for \(S_0=N_{E/F}(1+\beta/C(T))\).
To see this, divide \(N_{M/K}F_0\) by \(N_{E/B}\beta\).
By the norm calculation in
Proposition~\ref{rev-odd-wild-fourier-result},
\(N_{M/K}F_0=\lambda^{-4}b^{e+4}J_{\rm norm}S_0\)
with \(J_{\rm norm}\in k^\times U_K^{2n+1}\).
Also \(N_{E/B}\beta/b^{e+4}\) is a residue
constant times a principal unit of \(B\), hence belongs to
\(k^\times U_K^{2n}\). The character \(\kappa\) is trivial on
this group by the linear-unit calculation in the proof of
Lemma~\ref{rev-odd-stationary-chart-result}.

Write \(\beta=p_0^2+Xq_0^2\) in \(N\) and define
\[
 K_0=(\sqrt\gamma+1+y)p_0+aXq_0 .
\]
Then \(F_0+K_0\) is the coefficient relative to \(\omega\).
Here \(\theta\) and \(\beta=b/T\) are the source character and coefficient of \S\ref{rev-odd-cartier-norms}.
The two scaled Swans are \((2n-1)e+8n\) and \(2ne\).
The first is larger, so the scaled cutoff is
\(H=((2n-1)e+8n+g_0)/2\).
For an increment \(U+Vy\) at depth \(H\), the cross term in
the quadratic norm has \(N\)-depth at least \(H+e/2>n(e+4)\).
The tame norm to \(E\) introduces no higher term visible on the
ordinary subgroup. For example \(\Tr_{M/N}(U+Vy)=V\)
has depth at least \((H+e)/2\), and the quadratic norm of the
increment has depth at least \(H\).

In fact the diagonal squares give the Cartier coefficients
of \(\beta\omega\) and \((a^2X+\gamma)\beta\omega\).
Since \(\omega=dX/X\), these are \(p_0\) and
\(aXq_0+\sqrt\gamma\,p_0\), respectively, relative to
\(\omega\). They equal \(\Tr_{M/N}K_0\) and
\(\Tr_{M/N}(yK_0)\) since both \(y\) and \(y^2\) have
trace one. This gives the asserted displacement on each
component before summing the residue traces.
The contribution from \(K\) is ordinary with coefficient \(b/z\)
on its ordinary subgroup by the tame norm and \eqref{rev-odd-eq-11-1}.
Write \(\eta_0=\chi_z\AS(C(z))\kappa\).
On \(1+t z^n\) its value is \(Q(t)\), since \(n\) is odd
and the additive contribution is \(\Psi(c_{2n}t^2)=Q(t)^2\).

Set \(\delta=K_0/F_0\). Its scaled depth is at least
\(B=(n-1)e+4n\). This follows from
\(v_N(p_0)\ge(-n(e+4)+1)/2\) and
\(v_N(q_0)\ge(-n(e+4)+e)/2\).
The norm of \(1+\delta\) to \(E\) is in the ordinary range for
\(\theta\). The trace of \(\delta\) to \(N\) has depth at least \((B+e)/2\);
twice this integral valuation is strictly greater than \(n(e+4)\)
(and $n(e+4)$ is odd in the equality case). The quadratic norm has
depth at least \(B\), and \(3B>2n(e+4)\), so all third and higher
terms in the norm to \(E\) are invisible. As in \S\ref{rev-odd-cartier-norms} the contribution in excess
of the linear additive term is
\begin{equation*}
 D_\theta=\Psi\Res_N
  \frac{N_{M/N}K_0}{\beta\,N_{M/N}(1+T/z)}\,\omega.
\end{equation*}
Let \(v=[z^n]\Tr_{M/K}\delta\) and
\(q_2=[z^{2n}]e_2^{M/K}(\delta)\). Since \(B/e>n-1/2\), the depth bounds give
\(\Tr\delta\in\pp_K^n\),
\(e_2(\delta)\in\pp_K^{2n}\), and every higher coefficient
is in \(\pp_K^{2n+1}\).

On \(U_K^{n+1}\) the ordinary logarithmic
coefficient for \(\eta_0\) is \(C(z)+zC^\prime(z)\)
relative to \(dz/z\); on \(1+v z^n\) its value is \(Q(v)\).
Thus the inverse character factor at the shifted point, after the
linear additive cancellation, contributes
\(D_\theta Q(v)^{-1}\Psi(c_{2n}q_2)\).
On a unit \(1+n_1z+n_2z^2\), reciprocity in \S\ref{rev-odd-stationary-chart} gives
\[
 \kappa(R)=Q((\sqrt{c}/c_{2n})\sqrt{n_1})\Psi(a^2n_2).
\]
For the first digit evaluate the inverse of the geometric trace at
the corresponding linear unit; for the second use the square law
for \(\kappa\). It is enough to establish
\begin{equation}\label{rev-odd-eq-12-2}
 c_{2n} v^2=a n_1,\qquad
 D_\theta=\Psi(c_{2n}v^2+c_{2n}q_2+a^2 n_2).
\end{equation}
These equalities compare the fourth roots before reducing
the residual calculation to an additive sign.

Write \(e_j(T)\) for the coefficients of \(N_{E/B}(1+YT)\), and
\([b^d]\) for Laurent coefficient in \(b\), with scalar traces
from the tame algebra included. Define
\[
 a_i=c^{-i}[b^{-i}]e_{2ni-1}(T),\qquad
 b_h=c^{-h}[b^{-h}]e_{2nh-2}(T).
\]
The indices \(i,h\) start at one and an elementary
coefficient outside its rank is zero. Substitution
of \(b=cz^{-2n}(1+Az+O(z^2))\) gives
\begin{equation}\label{rev-odd-eq-12-3}
 n_1=\sum a_i,\qquad n_2=\sum b_h+A\sum_{i\ {\rm odd}}a_i.
\end{equation}
Each positive-degree elementary term of the substituted norm, as
well as each corresponding power trace, has positive \(z\)-valuation.
In particular at degree one only linear expressions in those terms
survive, and at degree two only products of length at most two do.

For detail on the two trace digits of \(\delta\), set
\(d_i=ni-1\). The analogue of \eqref{rev-odd-eq-9-1} is
\[
 \delta=\sum_{j\ge0} z^{-j}
           (A_0 J T^j+A_1 L T^j).
\]
The multipliers
\(A_0=\sqrt\gamma+1+y,\ A_1=aX^{-(n-1)/2}/\sqrt{c}\)
have leading terms \(a z^{-1}\) and
\((a/\sqrt{c})z^{n-1}\), respectively.
Each separate summand has at least the preceding lower bound on
\(v_M(\delta)\), and the depths tend to infinity with \(j\).
Thus only the leading coefficients of the multipliers can contribute
at the minimal integral trace and pair depths \(n\) and \(2n\).

Write \(v=\sum v_i\) by collecting the linear terms at depth \(n\).
For odd \(i\) the contribution to \(v\) is the quantity
\(a c^{(-i-1)/2}[b^{(-i-1)/2}]
\Tr_{E/B}(J T^{d_i})\);
for even \(i\) it is
\((a/\sqrt{c})c^{-i/2}[b^{-i/2}]
\Tr_{E/B}(L T^{d_i})\).
The first norm grade of Newton's identity equates
\([b^{-i}]e_{2ni-1}(T)\) with the same coefficient
of \(\Tr(T^{2ni-1})\).
Since \(T^{2ni-1}=(L T^{d_i})^2+b(J T^{d_i})^2\),
Frobenius and parity give \(c_{2n} v_i^2=a a_i\). This is the first
identity of \eqref{rev-odd-eq-12-2}.

For even \(h\) put
\[
 W_h=c^{-h}[b^{-h}]e_2(T^{nh-1}).
\]
Using \(\equiv\) for equality after absolute trace, the second
trace digit satisfies
\begin{equation}\label{rev-odd-eq-12-4}
 c_{2n} q_2\equiv a^2\sum_{h\ {\rm even}}W_h+
 a\sum_{d_i\ {\rm odd}}a_i+a^2\sum_{i<j}a_i a_j.
\end{equation}
In the identity for \(e_2\) of
a sum, cross terms are the trace of the product plus the product of
the traces. Products of traces give \(\sum_{i<j}v_i v_j\), which
produces the last term of \eqref{rev-odd-eq-12-4} by Frobenius. In a trace of a
product between the two different columns, the two indices must add
to an odd integer \(l\), by comparing exponents modulo \(2n\).
All \(l+1\) placements give the same product, so cancel.
For two terms of the same column the indices add to \(2d_i\).
In addition to the diagonal elementary coefficient there are \(d_i\)
strict lower triangular pairs, each giving the trace of the square
of the term with index \(d_i\). The square indexed by \(d_i\) gives \(a a_i\) when
\(d_i\) is odd, because only one column survives the required parity
of the \(b\)-coefficient. The two diagonal elementary coefficients
give \(a c^{-i}D_i\) after their leading multipliers, where
\[
 D_i=[b^{-i-1}]e_2(J T^{d_i})
             +[b^{-i}]e_2(L T^{d_i}).
\]
Squaring gives \(c^{-2 i}D_i^2=W_{2i}\); the mixed term
in \(e_2((L T^{d_i})^2+b(J T^{d_i})^2)\) has odd \(b\)-parity.
This proves \eqref{rev-odd-eq-12-4}.

It remains to express the ordinary additive sign in source variables.
Two identities in the first two norm grades suffice. For even \(h\),
put \(d=nh-1\); for odd \(h\), put
\(A_h=[b^{(-h-1)/2}]\Tr(LJ T^{nh-2})\).
Then
\begin{equation}\label{rev-odd-eq-12-5}
 \begin{aligned}
 W_h&=b_h+\sum_{i<j,\ i+j=h}a_i a_j+
              \binom d2a_{h/2}^2 &&(h\text{ even}),\\
 b_h&=c^{-h}A_h^2+
             \sum_{i+j=h,\ j\ {\rm odd}}a_i a_j &&(h\text{ odd}).
 \end{aligned}
\end{equation}
For the first identity express \(e_2(T^d)\) in elementary
symmetric functions. Only the term \(e_{2d}\) and products of two
first-grade terms survive. The coefficient of \(e_{2d}\) is one,
by taking the roots of a pure degree-\(2d\) polynomial (in
characteristic two these are \(d\) double roots). For a product of
distinct odd elementary degrees adding to \(2d\), specialize to the
union of roots of two pure polynomials of those degrees. The coefficient
of the product of their constant terms on the left is zero (the
larger degree exceeds \(d\)), while \(e_{2d}\) contributes one.
For the repeated degree \(d\), use a pure degree-\(d\) polynomial:
the coefficient is \(\binom d2\).

For the second identity differentiate \(N(1+YT)\) with
\(u\,d/du\). This derivation on \(B\) is \(b\,d/db\) and
\(u\,dT/du=bJ^2\). In the logarithmic derivative the linear term
of degree \(2nh-2\) is the trace of
\(bJ^2 T^{2nh-3}\). Splitting one factor \(T=L^2+bJ^2\)
and taking odd \(b\)-powers gives \(A_h^2\) with the stated
scalar. Multiplying back by the norm gives the indicated products:
the differentiated first-grade factor of \(b\)-degree \(-j\)
contributes precisely when \(j\) is odd.

In \eqref{rev-odd-eq-12-3}--\eqref{rev-odd-eq-12-5}, the pairs of indices of the same parity cancel
using \(W_h\); those of opposite parity cancel using the odd \(b_h\).
Also \(\binom{2ni-1}{2}\equiv d_i\pmod2\).
The right side of the second identity in \eqref{rev-odd-eq-12-2} is consequently
\begin{equation}\label{rev-odd-eq-12-6}
 \Psi\!\left(a\sum_{i\ {\rm even}}a_i+
                 a\sum_{h\ {\rm odd}}c^{-h/2}A_h\right).
\end{equation}
Half-integer powers of residue units use the unique square root in
the finite residue field.

In the source residue replace the quadratic denominator by
\(1+AT+XT^2\): the trace of \(1/z\) equals \(A+O(X^{-1})\)
and its quadratic norm equals \(X+O(1)\). Errors have scaled
\(N\)-depth at least \(4n+e\) and \(8n\), while the numerator
has depth at least \(-e\). Both errors are therefore invisible.
The quadratic norm identity in \S\ref{rev-odd-cartier-norms} still reads
\[
 (N K_0/\beta)\omega
  =a^2X\omega+\sqrt\gamma\,d\log(X\beta)
         +aX p_0q_0\,\omega/\beta .
\]
The denominator is congruent to one modulo the maximal ideal on
each component. Thus division preserves the residue of the logarithmic
derivative, which is zero since
\(v_N(X\beta)/g_0=-((n+1)e+4n)/g_0\) is even.

For the two other terms the tame trace retains powers of \(X\)
divisible by \(n\). In the mixed term use
\(p_0=p_E,\ q_0=\sqrt c X^{(n-1)/2}q_E\) for
\(\beta=p_E^2+bq_E^2\).
Put \(V=bT^{2n}/c\). The pure part is
\[
 a^2T^{-2}\sum_{j\ge1}V^j(1+AT)^{-nj}\,\omega
\]
and the mixed part is
\[
 (a/\sqrt c)T^{n-2}LJ
           \sum_{j\ge0}V^j(1+AT)^{-nj-(n+1)/2}\,db .
\]
Indeed the first surviving powers in the expansion in \(XT^2\) are
\(n-1\) and \((n-1)/2\), respectively. In the pure part odd \(j\)
without \(AT\) vanish by parity in \(u\). At \(j=2i\) the
absolute trace gives \(a a_i\) by Frobenius and the first norm
grade. A single \(AT\) at odd \(j\) gives \(a a_j\), canceling
the odd indices. Higher powers have positive valuation.
The initial mixed valuation relative to \(\omega\) is at least
\((8n-e-7)/2\ge-3\), since \(T\) has \(E\)-depth four.
Hence the mixed residue gives precisely the odd \(h\)-sum in \eqref{rev-odd-eq-12-6}.

This proves \eqref{rev-odd-eq-12-2}. In particular
\(v=(\sqrt c/c_{2n})\sqrt{n_1}\), and \(Q(v)^2=\Psi(c_{2n}v^2)\).
The multiplier of Proposition~\ref{rev-odd-wild-fourier-result} is
therefore
\[
 \mathcal L=D_\theta Q(v)^{-1}\Psi(c_{2n}q_2)
          = Q(v)\Psi(a^2 n_2)=\kappa(R)=\kappa(S_0).
\]
In the remaining ratio \(2n(2e+4)\equiv4\pmod8\).
Thus \(G^{2n(2e+4)}=\Psi(1)\) and the reciprocal
\(\kappa(b)^{-(2e+4)}\) cancels it, since
\(\kappa(b)^2=\Psi\Res_K(a/z)\,d\log b=\Psi(1)\).
Here \(G^4=\Psi(1)\). Indeed translating the square of the
sum defining \(G\) and using the polar form
\(\Psi(c_{2n}xy)\) leaves just the digit
\(1/\sqrt{c_{2n}}\), since the additive character is
normalized by the absolute trace. Squaring the value at
that digit gives the assertion. The induction constants
were computed in Proposition~\ref{rev-odd-wild-fourier-result}.
This proves \eqref{eq:odd-high-scalar}.
Lemma~\ref{rev-odd-interpolation-result} restores the inputs
with \(c_{2n}=0\), including all tame and unramified
parts. The exact determinant and conductor identities give the
remaining additive and spectral parameters.

\end{proof}

\subsection{Completion of the scalar comparison and covariance}

\begin{theorem}[Scalar comparison for the odd Fourier parameter]
\label{rev-odd-scalar-comparison}
For every quasi-character of \(F^\times\), the scalar-twisted Weil and Godement--Jacquet epsilon factors coincide for every spectral parameter and every nontrivial additive character.
\end{theorem}
\begin{proof}
Put \(m=\Sw_F(\chi)\). Lemma~\ref{lem:odd-scalar-gj} and the distinct
breaks \(s/4,m\) give the same logarithmic conductor exponent
\(\max(s,4m)\). Proposition~\ref{prop:odd-full-determinant} gives
additive-character covariance, so it suffices to compare the central
factors for the fixed logarithmic character.

For \(4m<s\) the determinant expansion in the proof of
Lemma~\ref{lem:odd-scalar-gj} gives the twisted minimal type on
the same field with coefficient \(\beta+C\) and label
\(\xi_{\rm odd}(\chi\circ N_{E/F})\). Indeed \(j_\chi=(s+1)/2\)
and the scalar shift leaves the leading term and the generated
field unchanged. Its Fourier datum is precisely \(R'\) of
\eqref{eq:tame-pullback}. That arithmetic identity and
Theorem~\ref{thm:odd-standard-comparison} for the twisted type
therefore prove the whole comparison below the quartic break.
For \(4m>s\), Corollary~\ref{cor:odd-swan-one-scalar-tests}
gives \(m=1\).
Proposition~\ref{rev-odd-even-scalar-result} proves every even
\(m\ge2\).

For the two remaining small odd conductors, use
Proposition~\ref{prop:odd-uniform-scalar-three-comparison} at \(m=3\)
and Proposition~\ref{rev-odd-swan-five} at \(m=5\). The latter uses
Proposition~\ref{prop:odd-scalar-five-nondegenerate-comparison} for
the characters whose wild restriction has order eight.

Let \(m\ge7\) be odd. Theorem~\ref{thm:odd-high-scalar-comparison}
handles \(s<2m\). Since \(s\) is odd, in the remaining range
\(2m<s<4m\), Lemma~\ref{rev-odd-interpolation-result} reduces
the comparison to nonzero ordinary coefficients over finite residue
fields. Write \(m=2n+1\), so \(n\ge3\). Apply
Proposition~\ref{rev-odd-wild-fourier-result} when \(n\) is even and
Proposition~\ref{rev-odd-resolvent-result} when \(n\) is odd.
The interpolation lemma restores all ordinary coefficients and descends
the comparison to the original residue field.
\end{proof}

\subsubsection{Covariance below the quartic break}\label{rev-odd-covariance}

\begin{proposition}[Covariance below the quartic break]\label{rev-odd-covariance-result}
If the scalar break is below the odd quartic break, twisting the supercuspidal type twists its Fourier parameter by the same character. Consequently the Fourier bijection extends to the scalar-twist orbits of the odd minimal types.
\end{proposition}
\begin{proof}

Write \(s\) for the odd quartic Swan, \(m=\Sw\chi\) (zero in
the tame case), and \(j=(s+1)/2\). Whenever \(4m<s\),
\begin{equation}\label{rev-odd-eq-13-1}
       \Sigma(\pi\otimes(\chi\circ\det))\simeq\Sigma(\pi)\otimes\chi .
\end{equation}
On the quartic period-four chain, the \(i\)-th characteristic
coefficient of \(Y\in\frP^j\) has \(F\)-valuation at least
\(\lceil ij/4\rceil\), by adding the chain weights in each term of the
principal minors. Thus \(\tr Y\) is in the ordinary range
\(v_F>m/2\), and all higher terms of \(\det(1+Y)\) are beyond \(m\).
The twisted type has ordinary coefficient \(\beta'=\beta+C(T)\) and
field character \(\xi'=\xi_{\rm odd}(\chi\circ N_{E/F})\), where \(C\)
is the ordinary Laurent coefficient for \(dT/T\), zero in the tame
case. The scalar shift preserves \(F[\beta]=E\). Its Fourier inducing
character is therefore
\begin{equation}\label{rev-odd-eq-13-2}
       \theta'=\theta\,(\chi\circ N_{E/F})\,\AS_\Psi(-C).
\end{equation}
Thus \(b'=T\beta'\) and \eqref{rev-odd-eq-13-2} give precisely
the second tame map and the character of \eqref{eq:tame-pullback}.
Since the arithmetic normalization is the same on the two
sides, \eqref{eq:tame-pullback} proves \eqref{rev-odd-eq-13-1}
directly.

Two odd members in one scalar-twist orbit necessarily differ by a
twist with \(4m<s\). Otherwise the unique dominant scalar break gives
even Swan \(4m\) by \eqref{eq:odd-high-scalar}. On the Weil side, a twist with dominant scalar break \(4m\ge s\) would have even Swan \(4m\), so it cannot produce another odd member. Thus the odd bijection extends by twisting to
mutually inverse assignments on the scalar-twist closures,
independently of the chosen odd representative.
\end{proof}

\section{Quadratic tests of the odd Fourier construction}\runningguide{Part \thepart\quad\S\thesection\qquad Quadratic tests of the odd Fourier construction}
\label{rev-odd-quadratics}
The scalar-minimal ramified test and the odd quartic source have distinct breaks. On the automorphic side the two field evaluations are obtained from the Rankin--Selberg integral. On the Weil side the same evaluations arise from the Fourier pairing and interchange of its two field norms. The final descent treats scalar twists of the quadratic test.

\subsection{The two field norms and determinant stability}

\subsubsection{The Rankin--Selberg integral and the resultant}\label{rev-odd-endpoints}

\begin{proposition}[The two endpoint factors]\label{rev-odd-endpoints-result}
Let \((\pi,\Sigma)\) be the odd quartic pair, write
\(s=\Sw\Sigma\), and let \(\beta\in E\) and
\(\xi=\xi_{\rm odd}\) be its ordinary coefficient and full
field character. Put \(f_\beta(W)=N_{E/F}(W+\beta)\).
For a scalar-minimal ramified quadratic test \(\tau\) of Swan
conductor \(r_\tau\), write \(E_\tau,\beta_\tau,\vartheta_\tau\)
for its type field, ordinary coefficient, and full field character,
and put \(g_\tau(W)=N_{E_\tau/F}(W+\beta_\tau)\).
Its Rankin--Selberg factor \(\eps_F(z,\pi\times\tau,\psi_F)\) is
\begin{equation}\label{rev-odd-eq-14-1}
 \xi(g_\tau(\beta))^{-1}\vartheta_\tau(f_\beta(\beta_\tau))^{-1}
               q^{\max(2s,4r_\tau)(1/2-z)}.
\end{equation}
For every regular unramified quadratic test, the automorphic and
arithmetic factors agree.
\end{proposition}
\begin{proof}

Put \(j=(s+1)/2\).

For lower tests, put \(a=\lceil s/4\rceil,\ d=4a-s\in
\{1,3\},\ X=T^a\beta\). For an unramified test of depth \(h<s/4\)
put \(A=T^a C,\ D=a-h\), with ordinary coefficient \(C\) of \(\eta\)
as in \S\ref{rev-period-calc-4}. First suppose the positive-depth leading term is nonscalar,
or the test is tame. For a lower ramified test put
\(r_\tau=2t-1,\ 2r_\tau<s,\ A=T^{a-t}X_\tau,\ D=a-t\).
In both cases \(v_F(A)>d/4\) in the common algebraic closure.
Let \(g_A\) be its quadratic polynomial, \(Y=g_A(X)\) and
\(B=\Phi_X(A)\), where \(\Phi_X\) is the quartic multiplication
polynomial. We use the \emph{unscaled} grouped basis \((1,X,Y,XY)\) of \(E/F\).
The four valuations \(0,d,2d,3d\) are distinct modulo four and
therefore split the entire type chain. No division by \(T\)
is made at the middle root. The generic character in this basis
is \(\psi_a\) on all three simple roots.

The upper-left and upper-right polynomial calculations of \eqref{rev-unr-polynomial}
have no factors of \(T\). The normalizer
\(U=P_0(M_B^{-1})M_Y\) is upper, has generic value one, and preserves
the type chain. In dividing
\(\Phi_X=g_A^2+(a_0+a_1 W)g_A+b_0+b_1W\), their respective depths
for \(a_1,a_0,b_1,b_0\) are at least
\(1,\lceil d/2\rceil,d,d\), with equality in the last bound.
This follows from \(v_F([W^{4-i}]\Phi_X)\ge\lceil i d/4\rceil\)
and \(v_F(A)>d/4\). In the upper block \(J\) of \eqref{rev-unr-polynomial} they give
the entries in positions \(13,24,23,14\) depths at least
\(\lceil 2d/4\rceil,\lceil 2d/4\rceil,1,d\).
The entry \(V_{12}=a_1\) has depth at least one. These are exactly
sufficient for the weights just given. In the unramified test
\(B/b_0\in U_K^{D}\); in the ramified test the type seed has the
prescribed character on every field element.

All blocks of the radical come from the weights \(i d\),
\(0\le i\le3\): an entry at \((i,{i'})\) has depth at least
\(\lceil(j+({i'}-i)d)/4\rceil\). The upper-left two-by-two block has
diagonal, upper and lower depths
\(l=\lceil j/4\rceil,\ b=\lceil(j+d)/4\rceil,\
f=\lceil(j-d)/4\rceil\). Here \(l=\lceil a/2\rceil\),
\(b=\lfloor a/2\rfloor+1\) and \(b+l=a+1\).
The mirabolic proof of \S\ref{rev-period-calc-4} works on this chain: use the character
type \(E^\times(1+\frP^j)\) of Definition~\ref{def:odd-Fourier-data} and the row-ideal
argument with period four. On the top-block domain the opposite test transported by \(\diag(1,T^D)\)
cancels the ordinary source phase exactly. For the lower triangular
factor in the test coordinates the diagonal entries have depth
\(l\), the lower entry has depth \(f+D\); the upper denominator
error has depth \(b+l\). For an unramified test
\(f+D\ge\lfloor h/2\rfloor+1\), and for a ramified test
\(f+D\ge\lfloor t/2\rfloor\), precisely the required ranges.
When \(D=0\) only the case \(d=1\) occurs.

For the dual column, the first row of the source lower block has
depths \(b_1'=\lceil(j-2d)/4\rceil,\ b_2'=\lceil(j-d)/4\rceil\).
Pairing with the column cuts its entries to depths \(a+1-b_i'\).
At these depths the upper column matrix belongs to \(1+\frP^j\)
and has trivial ordinary value. Explicitly its positions \(14,24\)
require depths \(\lceil(j+3d)/4\rceil,\lceil(j+2d)/4\rceil\),
which are exactly the two cuts. Its self-dual volume is
\(q^{b_1'+b_2'-a-1}=q^{-d}\). The first-column support argument
in \S\ref{rev-period-calc-4} gives \(g={\varkappa} M_B^{-1}\) modulo \(N_2\), with the same
top-block subgroup as in the original integral. Indeed \(P_0(g)M_Y\)
fixes \(1\) after the upper block has been displayed as in \S\ref{rev-period-calc-4};
extracting \(U\) leaves the block ordinary trace of (\eqref{rev-unr-block-trace}).
The quotient volume therefore cancels, and \(|\det g|=q^{2d}\).

For the unramified quadratic field the test value on \(B\)
is \((-1)^d\eta(B)=-\eta(B)\), from its scalar \(F\)-part of
valuation \(d\) and its principal-unit action. For a
ramified quadratic test it is \(\vartheta_\tau(B)\). The source
value is \(\xi(Y)\). With \(Y=T^{2a}g_C(\beta)\) and
\(B=T^{4a}f_\beta(C)\) (use \(C=\beta_\tau\) for a ramified
test), additive transport cancels the central powers and gives
spectral exponent \(8a-2d=2s\). This proves \eqref{rev-odd-eq-14-1} below the
quartic break and gives the lower unramified answer with its minus
sign. In the low scalar-leading unramified case transfer the scalar
to the quartic as in \S\ref{rev-period-calc-4}, using the representation identity \S\ref{rev-odd-covariance}.

For an unramified test
with \(4h>s\), take \(A=T^h\beta\) and \(d'=4h-s>0\). In the
powers of \(A\) the physical chain weights are \(i d'\).
The integral basis \(T^{-\lfloor i d'/4\rfloor}A^i\) has the four
distinct residue weights. Put \(l=\lceil h/2\rceil\).
On the lower triangular \(\mathsf K_l\) factor in
\S\ref{rev-period-calc-5} every entry has physical depth at least
\(4l+(i-k)d'\ge4\lceil h/2\rceil\ge j\), \(i\ge k\).
Thus it acts by the ordinary law. The source polynomial reduces
to \(W^4\); all other steps of \S\ref{rev-period-calc-5}, including its projected
middle digit and scalar-leading argument, apply. The answer divided by
\(\eps_F(\tau_\eta)^4\) is
\(\xi(g_C(\beta))^{-1}\eta(f_\beta(C)/C^4)^{-1}\).

We also need this calculation for \(\tau=\tau_0\chi\), with
\(\tau_0\) minimal ramified of Swan \(r=2t-1\) and
\(h=\Sw\chi>\max(s/4,r/2)\). Write \(\gamma,\lambda_0\) for
its untwisted coefficient and character, \(c=C_\chi\),
\(C=c+\gamma\), \(Z=T^h C\), and \(N=N_{E_{\tau_0}/F}\).
Then \(T^h\gamma\) has test-field valuation \(2(h-t)+1\ge1\),
so \(Z\) has nonzero scalar residue even for \(r=2h-1\).
Use Lemma~\ref{lem:quadratic-companion-projector} in \((1,Z)\).
As \(\Phi_A\equiv W^4\bmod T\), the multiplier
\[
 Z^4/\Phi_A(Z)\in 1+T\OO_F[Z]
\]
acts by \(\lambda_0(\chi\circ N)\). Indeed \(Z\) is invertible
in this order and the order is complete. On the source the lower
bound just proved applies unchanged. In the comparison with the
nilpotent matrix the two middle digits agree, since the source
matrices agree modulo \(T\) and \(2l+1>h\).
Thus the integral argument of \S\ref{rev-period-calc-8} gives, with
\(g_C(W)=N(W+C)\) and \(U=f_\beta(C)/C^4\),
\[
 \frac{\eps_F(z,\pi\times\tau,\psi_F)}
      {\eps_F(z,\tau,\psi_F)^4}
   =\xi(g_C(\beta))^{-1}\lambda_0(U)^{-1}\chi(NU)^{-1}.
\]
By Lemma~\ref{lem:quadratic-high-scalar-gj} the fourth power
in the denominator contributes \(\lambda_0(C)^{-4}\),
\(\chi(N(C)/c^2)^{-4}\) and \(\eps_F(z,\chi,\psi_F)^8\),
since the trace phase has fourth power one. Hence the test
character has argument \(C^4 U=f_\beta(C)\), and the inverse
scalar character has argument
\[
 (N(C)/c^2)^4 NU
  =N_{E\otimes_F E_{\tau_0}/F}(1+(\beta+\gamma)/c).
\]
This uses only determinant norms, including in the inseparable case.

For an upper scalar-minimal ramified test \(2r_\tau>s\), put
\(t=(r_\tau+1)/2,\ A=T^t\beta,\ d'=4t-s>2\).
Repeat the period-two projection of \S\ref{rev-period-calc-7}. In the scaled powers
\((1,A,A^2/T,A^3/T)\) the four physical weights are
\(b_i=2w_i+i(d'-2)\) with \((w_0,w_1,w_2,w_3)=(0,1,0,1)\).
For \(i\ge k\) a lower entry of the auxiliary radical at level \(t\)
has depth at least
\[
 4\lceil(t+w_k-w_i)/2\rceil+b_i-b_k
           \ \ge\ 2t+(i-k)(d'-2)\ \ge\ j .
\]
This includes \(d'=3\) and \(t=1\). Multiplication by \(A\)
increases the auxiliary chain depth by one, by its companion
matrix and \(v_F([W^{4-i}]\Phi_A)\ge\lceil i d'/4\rceil\).
The field element \(g_{X_\tau}(A)/T\) is an auxiliary integral
automorphism with unit determinant, since \(d'>2\);
\(\Phi_A(X_\tau)/T^2\) is also a unit by the resultant.
Thus every field-eigenvalue, column cut, ordinary projector,
and Haar computation of \S\ref{rev-period-calc-7} applies. This proves \eqref{rev-odd-eq-14-1} above
the quartic break. Equality of breaks is impossible since \(s\) is odd.
For fixed type fields, labels and matrix characters the coefficient
check in Lemma~\ref{lem:quadratic-scalar-as-descent} applies to
the scalar-dominant product above. For \eqref{rev-odd-eq-14-1}
it is even simpler. Write \(\gamma=\beta+\beta_\tau\),
\(M=\max(s/4,r_\tau/2)\). At every pair of roots
\(v_F(\gamma)=-M\) in the extended valuation. Thus a change
\(\delta_1+\delta_2\) as in that check gives
\(Y=(\delta_1+\delta_2)/\gamma\) of valuation \(>M/2\).
Both relative norms of \(1+Y\) are ordinary, their higher terms
have valuation \(>M\), and the combined linear trace again vanishes.

For the arithmetic comparison over the unramified quadratic constant
extension \(K/F\), use \(E_K=E K\) with type label
\(\unr_{E_K}(-1)(\xi\circ N_{E_K/E})\).
The resulting odd parameter is precisely \(\Sigma|_{W_K}\).
Indeed local Fourier transform and the monomial pushforward commute
with extension of constants; with the bare norm label the only
difference from the normalized Fourier parameter is unramified.
The determinants agree by Proposition~\ref{prop:odd-full-determinant}
and \(v_{E_K}(T)=4\). At the
logarithmic additive character, unramified induction gives
\(\eps_K(\Sigma|_{W_K})=(-1)^s\eps_F(\Sigma)^2\).
For the bare norm label Proposition~\ref{prop:odd-arithmetic-basic}
gives \(\eps_F(\Sigma)^2\), since
the trace phase squares to one. The unramified quotient \(z_0\)
therefore satisfies \(z_0^4=1,\ z_0^s=-1\), hence \(z_0=-1\).
The corrected label implements exactly this twist since all the
local field maps in the odd Fourier family have residue degree one.
Now ordinary induction reduces the unramified quadratic comparison
to the \emph{proved} scalar comparison over \(K\), with induction
constant to the fourth power one. In the lower range the corrected
label contributes \((-1)^{v_{E_K}(\beta+C)}=-1\); in the upper
range it contributes \(+1\). Norm transitivity gives exactly the
analytic field values above and
\(\eps_K(\eta)^4=\eps_F(\tau_\eta)^4\).
Transferring an arbitrary \(F\)-scalar twist to the quadratic character preserves regularity; hence the comparison also holds on the full scalar-twist orbit of the odd sources.

\end{proof}

\subsubsection{Determinant stability at the boundary}\label{rev-odd-boundary}

\begin{proposition}[Determinant stability for ramified quadratic tests]\label{rev-odd-boundary-result}
Let $s$ be the odd quartic Swan conductor and $r$ the odd Swan
conductor of a scalar-minimal ramified quadratic test. The two
epsilon factors agree when $4r<s$ or $r\ge s$. For a twist of the test by a scalar character of Swan conductor
$h>\max(s/4,r/2)$, they agree if $h>s/2$ or $h\ge r$.
\end{proposition}
\begin{proof}

Put $\alpha=s/4$ and $b=r/2$. We use strict determinant
stability in the form of \cite[Theorem~4.6]{DeligneHenniart}.
If $V$ has
one positive break $H$, and $U$ is virtual of rank zero and determinant
one with largest break strictly below $H/2$, then
$\eps(V\otimes U,\psi)=1$. On the integral side, use the
two field-character values in Proposition~\ref{rev-odd-endpoints-result},
with the notation of its proof.

For a lower minimal ramified test with \(4r_\tau<s\), the two
terms of \(g_\tau(\beta)/\beta^2-1\) have \(E\)-depths at least
\(s-2r_\tau+2\) and \(2s-4r_\tau\). Both are ordinary.
After multiplication by \(\beta\) the first is a scalar of quartic
trace zero, the second has positive valuation. The unit
\(f_\beta(\beta_\tau)/N\beta\) has test-field depth at least
\(s/2-r_\tau>r_\tau\). Thus \eqref{rev-odd-eq-14-1} equals
\(\eps_F(\pi)\eps_F(\pi\omega_\tau)\) by the scalar
formula, since \(\Sw\omega_\tau\le\lfloor r_\tau/2\rfloor
<s/8\). Strict determinant stability gives the same Weil expression.

For \(r_\tau>s\), \(g_\tau(\beta)/N\beta_\tau-1\) has \(E\)-depth
greater than \(s\): its terms have depths at least \(2r_\tau-s+2\)
and \(4r_\tau-2s\). In the unit \(f_\beta(\beta_\tau)/\beta_\tau^4\),
the term of degree \(i\) in the roots divided by \(\beta_\tau\)
has \(E_\tau\)-depth at least \(i(r_\tau-s/2)\).
This is ordinary. After multiplication by \(\beta_\tau\) the
linear term is an \(F\)-scalar of quadratic trace zero and every
higher term has positive valuation. Thus its test value is one.
Since \(\Sw\omega_\pi\le\lfloor s/4\rfloor<r_\tau/4\)
(the restriction of the odd type to sufficiently deep scalar units
has trivial quartic trace), the rank-two scalar formula gives
\(\eps_F(\tau)^3\eps_F(\tau\omega_\pi)\).
Equivalently the bound on \(\omega_\pi\) follows from the scalar determinant and the single Weil break \(s/4\).
Strict determinant stability gives exactly these two factors on
the Weil side.

One can also remove all scalar-dominant ramified tests of integral
break \(h>s/2\), by determinant stability.
Write the test as in \S\ref{rev-period-calc-8}, put \(c=C_\chi,\ C=\beta_{\tau_0}+c\)
and \(\lambda_c=\lambda_{\tau_0}(\chi\circ N)\).
Here \(t_0\le h,\ v_F(C)=-h,\ v_F(\Tr C)\ge1-t_0\).
In the high analytic formula obtained above from \S\ref{rev-period-calc-5}/\S\ref{rev-period-calc-8},
\(g_C(\beta)/NC-1\) has \(E\)-depth greater than \(s\). Its two
terms have depths at least \(4(h+1)-s,\ 8h-2s\).
The argument \(f_\beta(C)/C^4\) differs from 1 by terms of
test-field depth at least \(i(2h-s/2)\) in degree \(i\).
On units of depth \(>h\), the \(\lambda_c\) has ordinary law
with coefficient \(C\): the quadratic norm error in the scalar
twist is beyond \(h\) and the inducing character is ordinary there.

After multiplication by \(C\), the linear term has quadratic trace
zero and all terms of degree at least two have positive valuation.
Consequently the analytic answer divided by \(\eps_F(\tau)^4\)
is just \(\omega_\pi(NC)^{-1}\). For the character \(\omega_\pi\)
of depth \(<h/2\), the high scalar GJ formula applied to
\(\tau_0\chi\omega_\pi\) and \(\tau_0\chi\) uses the same coefficient
\(c\), since \(\omega_\pi\) is trivial on the scalar ordinary subgroup.
The scalar Tate quotient is \(\omega_\pi(c)^{-1}\), appearing twice,
and the remaining norm term is \(\omega_\pi(NC/c^2)^{-1}\); together they give
\(\eps_F(\tau\omega_\pi)/\eps_F(\tau)=\omega_\pi(NC)^{-1}\).
Strict determinant stability for the dominant test parameter of break
\(h>2(s/4)\) gives the same Weil expression. For \(h<s/4\) a lower
scalar twist transfers to the odd source by \S\ref{rev-odd-covariance}. Thus the extra
integral-break arithmetic range for an odd representative is
\(s/4<h<s/2\); the two endpoints are never integral.

For determinant stability at the boundary, the central-weight Brauer argument
of \S\ref{rev-odd-variation} gives a strict inequality after restriction. Suppose an
irreducible Weil representation has break \(d\) with reduced denominator
two or four. In \S\ref{rev-odd-variation} write it as an integral virtual sum of inductions of
characters \(\lambda_L\), each nontrivial on the last ramification group
at \(d\). We use that representation's finite Galois quotient, after an
unramified twist if necessary. The subgroup for \(L\) contains the last
group and so do all its conjugates. The permutation action defining
\(L/F\) consequently has largest positive break strictly below \(d\),
and \(\lambda_L\) has break exactly \(\psi_{L/F}(d)\). Every such
extension is wildly ramified: a tame extension of odd ramification
index \(e_L\) would give the nonintegral Swan \(e_Ld\) to a character.
The Herbrand function \(\psi_{L/F}\) is convex, vanishes at zero, and
has a strict increase of slope at a positive break below \(d\).
Thus for \(H\ge d\),
\[
                 2\psi_{L/F}(H/2)<\psi_{L/F}(H).
\]
Indeed equality at the midpoint would make it affine on \([0,H]\).
This also applies to non-Galois inducing fields by using their normal
closures. An unramified twist leaves the ramification inequalities
unchanged. In comparisons against a virtual twist of rank zero and
trivial determinant the induction constants cancel.

This proves the remaining minimal endpoint \(r_\tau=s\) in \eqref{rev-odd-eq-14-1}.
On the Weil side take \(\rho_\tau\) of break \(d=s/2\). The Herbrand inequality \(2\psi_{L/F}(s/4)<\psi_{L/F}(s/2)\) established above gives, on each inducing field, that the restriction of
\(\Sigma-(\omega_\pi\oplus1^{\oplus3})\) has largest break at most
\(\psi_{L/F}(s/4)<\Sw(\lambda_L)/2\). Strict determinant
stability and induction therefore give
\(\eps(\tau)^3\eps(\tau\omega_\pi)\).
In the automorphic calculation for \eqref{rev-odd-eq-14-1}, the two terms in \(g_\tau(\beta)/N\beta_\tau-1\) have depths greater than \(s\).
The test unit \(f_\beta(\beta_\tau)/\beta_\tau^4\) is ordinary.
After multiplication by \(\beta_\tau\), its potentially limiting
second term has test-field valuation
\[
        v_{E_\tau}(e_2(\beta)/\beta_\tau)
            \ge s+2\lceil-s/2\rceil=1 .
\]
The first term again has zero quadratic trace, and the higher terms
have positive valuation. Finally
\(\Sw\omega_\pi\le\lfloor s/4\rfloor<r_\tau/4\),
so the scalar computation already given identifies the same two factors.

For the remaining scalar-dominant ramified tests, let \(\tau=\tau_0\chi\),
where \(\tau_0\) is scalar-minimal ramified of odd Swan \(r_0=2b\),
\(\alpha=s/4\), and \(h=\Sw\chi>\max(\alpha,b)\).
After the case \(h>2\alpha\) above, it suffices to treat
\(h\ge2b\). We work with central unitary factors; all the representations in the
dominant tensor product have the indicated unique top break \(h\),
giving spectral exponent \(8h\). Put
\[
 \begin{gathered}
 \gamma=\beta_{\tau_0},\qquad p=\Tr\gamma,\qquad n=N\gamma,\qquad \omega_0=\det\rho_0,\\
 c=C_\chi,\qquad C=c+\gamma,\qquad D=c+\beta,\\
 U=f_\beta(C)/C^4,\qquad V=f_\beta(c)/c^4 .
 \end{gathered}
\]
Write \(\lambda_0\) for the original test-field character and use
\(v_F(T)=1\) on the algebraic closure. Thus \(v_F(p)\ge 1/2-b\),
\(v_F(n)=-2b\). The high-range formula from Sections~\ref{rev-period-calc-5} and~\ref{rev-period-calc-8} gives
\[
 \eps(\pi\times\tau)/\eps(\tau)^4
   =\xi(g_C(\beta))^{-1}\lambda_0(U)^{-1}\chi(NU)^{-1},
\]
where \(N\) on \(U\) denotes the quadratic norm. All products over
roots below include their algebraic multiplicities.

The two unit arguments used below satisfy
\[
 \frac{g_C(\beta)}{D^2}=1+\frac pD+\frac n{D^2},\qquad
 \frac{NU}{V^2}=\prod_{x,y}
       \left(1+\frac{xy}{(c+x)(c+y)}\right),
\]
where \(x\) runs over the roots of \(f_\beta\) and \(y\) over the
conjugates of \(\gamma\), with their multiplicities.

For \(h\ge2b\) the Weil answer is
\(\eps(\Sigma\chi)\eps(\Sigma\chi\omega_0)\).
For \(h>2b\) use strict determinant stability against
\(\rho_0-(1\oplus\omega_0)\). For \(h=2b\) use the central-weight
Brauer decomposition of \(\Sigma\) at its break \(\alpha<h\).
Each dominant character \(\chi_L\lambda_L\) has break
\(\psi_{L/F}(h)\): the restriction of \(\chi\) retains this break
above the last break of \(L/F\), and \(\lambda_L\) has lower break.
The restricted virtual test has break at most
\(\psi_{L/F}(b)<\psi_{L/F}(h)/2\) by the midpoint inequality.
Apply strict determinant stability on each inducing field and descend
by induction.

For the analytic check, \(\Sw\omega_0\le\lfloor b\rfloor
<h/2\). The scalar twists \(\chi\) and \(\chi\omega_0\) have the same
ordinary coefficient \(c\) and the same middle integral, so their
Tate ratio is \(\omega_0(c)^{-1}\). The high rank-two scalar GJ formula
gives
\[
 \eps(\tau_0\chi)/\eps(\chi)^2
  =\lambda_0(C)^{-1}\psi_F(p)\chi(NC/c^2)^{-1}
  =\omega_0(c)^{-1}\psi_F(n/c).
\]
In fact \(1+\gamma/c\) is ordinary for \(\lambda_0\), with additive
phase \(\Tr(\gamma^2/c)=p^2/c\) of positive valuation.
The scalar norm unit is ordinary for \(\chi\) and gives
\(\psi_F(p+n/c)\). The sign at \(h=2b\) is retained here and its
fourth power is one.

Substituting the two scalar formulas, the product to evaluate is
\[
 \xi\bigl(g_C(\beta)/D^2\bigr)\lambda_0(U/V)\chi(NU/V^2),
 \qquad \lambda_0(V)=\omega_0(V).
\] Each increment in \(U/V\) has valuation
at least \(2h-\alpha-b>b\), so its test-field value is one.
The quartic argument \(1+p/D+n/D^2\) is ordinary, since
\(h-b\ge h/2>\alpha/2\). Its additive exponent is
\(p\Tr_{E/F}(\beta/D)\); the norm term has valuation
at least \(2h-\alpha-2b>0\). For the scalar argument the displayed
cross increments have valuation greater than \(h/2\), so products of
two increments disappear in its ordinary pairing. Its additive exponent is
\[
       \Tr_{E/F}(\beta/D)\sum_y\frac{cy}{c+y}.
\]
The sum differs from \(p\) at valuation at least \(h-2b\ge0\);
the trace multiplier has positive valuation. Thus the two additive
phases cancel in characteristic two. This proves the comparison
also at \(h=2b\).

The remaining minimal ramified arithmetic strip left by the
stability argument is \(s/4<r_\tau<s\). For a
scalar-dominant nonminimal test the cases left by this
argument satisfy \(\max(\alpha,b)<h<2\min(\alpha,b)\). The minimal field-character target remains \eqref{rev-odd-eq-14-1}.

\end{proof}

\subsection{Fourier pairings for minimal ramified tests}

\subsubsection{Two slopes greater than one}\label{rev-odd-fourier-pair}

\begin{theorem}[The Fourier pairing at slopes greater than one]\label{rev-odd-fourier-pair-result}
Let $W_1$ be the normalized odd quartic Fourier parameter of Swan
conductor $s_1>4$, and let $W_2=\rec_{2,F}(\tau)$ for a
scalar-minimal ramified quadratic supercuspidal $\tau$ of odd Swan
conductor $s_2>2$. For the logarithmic additive character the
central arithmetic epsilon factor of $W_1\otimes W_2$ is the product
of the two field-character values in \eqref{rev-odd-eq-14-1}.
The spectral factor is $q^{\max(2s_1,4s_2)(1/2-z)}$.
\end{theorem}
\begin{proof}
We apply Proposition~\ref{prop:two-fourier-pairing} with \(n_1=4\),
\(n_2=2\). The two slopes are distinct because \(s_1,s_2\) are odd.
The quartic normalization is that of
Lemma~\ref{lem:even-rank-fourier-normalization};
Lemma~\ref{lem:quadratic-fourier-normalization} identifies the second
block with \(\rec_{2,F}(\tau)\). Formula~\eqref{rev-odd-eq-16-1}
is the endpoint product \eqref{rev-odd-eq-14-1}, and
\(S=\max(2s_1,4s_2)\) gives the spectral factor.
\end{proof}

\subsubsection{Swan conductors three and one}\label{rev-odd-three-one}

\begin{proposition}[The two small Fourier blocks]\label{rev-odd-three-one-result}
The arithmetic tensor epsilon factor at quartic Swan three and scalar-minimal quadratic Swan one is the endpoint product \eqref{rev-odd-eq-14-1}.
\end{proposition}
\begin{proof}

Let \((n_1,s_1)=(4,3)\) and \((n_2,s_2)=(2,1)\). On the two type
fields write \(t_i=T_i(v_i)=v_i^{n_i}A_i(v_i)\), \(b_i=\ell_i v_i\),
\(\beta_i=b_i/t_i\), \(F_i(Y)=N_{E_i/F}(Y+\beta_i)\). The two field
labels are the \(\zeta_1=\xi\) and \(\zeta_2=\vartheta_\tau\).
Put \(\theta_i=\zeta_i\AS_\Psi(-\beta_i)\) and identify
the two \(b_i\)-traits by their common coordinate \(b\). In phase set
\[
 u_i=\zeta_i(t_i),\quad
 e_i=\zeta_i(\beta_i)^{-1}\Psi\Res(\beta_i\,dt_i/t_i),
 \quad a_i=\theta_i(b),\quad \eta_i=\zeta_i^{-1}|_{k^\times}.
\]
All computations below are after division by positive absolute values.
Unramified absolute-value twists are restored by the common Swan.
The finite-unit extension \(\mathcal R_i\) of \(\theta_i\) to the
\(b\)-torus, extended by zero at \(b=0\), has at infinity the tame
character \(D_i\) with \(D_i(1/b)=a_i\) and unit restriction \(\eta_i\),
by reciprocity on the torus. The ordinary coefficient of \(\theta_i\)
for \(db/b\) is \(\beta_i\), by \S\ref{rev-odd-covariance}. Its Swan is \(s_i\).
The central Tate evaluation at \(b=0\), for \(db\), gives
\(B_i=\eps_0(\theta_i,db)=\zeta_i(b/\beta_i)=u_i\).
Indeed its logarithmic central value is
\(\theta_i(\beta_i)^{-1}\Psi\Res(\beta_i\,db/b)\);
the scaling factor \(\theta_i(b)\) absorbs the additive value,
and \(\Res d\beta_i=0\). The Swan is odd.
Also \(a_i e_i=u_i\), since the character arguments cancel and the
remaining additive residue is \(\Res d\beta_i=0\).

Write \(\mathcal V_i=\widehat{\mathcal R}_i\), using the Fourier
shift \([1]\). At \(X=\infty\), \(T=1/X\), it has just the wild
block \(\widetilde W_i\) of rank \(n_i\) and Swan \(s_i\), by the
local \((0,\infty)\) transform. It is lisse on \(\mathbf G_{m,X}\).
At \(X=0\) its stalk is the unramified space
\(U_i=H_c^1(\mathbf G_{m,b},\mathcal R_i)\), of rank \(s_i\).
Only degree one occurs, as the punctured sheaf is wild at zero.
For a residue character \(\gamma\), let
\(G(\gamma)\) be the phase of \(\sum_{y\ne0}\gamma(y)\Psi(y)\).
Set \(g_i=G(\eta_i), h_i=G(\eta_i^{-1})\);
then \(g_i h_i=1\), including \(G(1)=-1\). The tame Tate factor
at infinity for \(db=(1/b)^{-2}d(1/b)\) is \(h_i/a_i\), including
the zero-extension convention when the inertia is trivial.
The identity \eqref{eq:loc-line} on the \(b\)-line gives
\[
 \Delta_i:=\det(\Fr|U_i)=-u_i h_i/a_i
\]
because \(s_i\) is odd.

In the local Grothendieck group at \(X=0\), the generic fibre of
\(\mathcal V_i\) has class \(U_i+L_i\). The line \(L_i\) has tame
inertia character \(\eta_i\) and uniformizer phase
\(l_i=-a_i g_i\). To see this including trivial tame inertia,
compactify the Fourier projection in \(b\). The finite \(b\)-line
is universally locally acyclic over \(X\) since the sheaf is pulled
back from \(b\) and tensored with the lisse Fourier kernel. Hence
the nearby-minus-special class is determined by the tame germ at
\(b=\infty\). Replace the input by a pure Kummer sheaf with that
germ, still zero-extended at the origin. For \(\eta_i\ne1\) its
special compact cohomology vanishes. At \(X=x\ne0\) the elementary
shifted Fourier sum is \(-a_i g_i\eta_i(x)^{-1}\) in phase.
For \(\eta_i=1\), its generic class is the unramified line of
value \(a_i\), and its shifted special class is
\(\unr(a_i)-\unr(q a_i)\) before
removing absolute values (using the unramified value).
The difference therefore has phase \(a_i=-a_iG(1)\).
The formula remains valid when the generic tame representation has
a unipotent extension.

Consequently \(\eps_0(L_i,dX)=l_i h_i=-a_i\). For the local factor at zero, the closed stalk cancels the zero-extension
factor of \(U_i\). Globally \(R\Gamma_c(\mathbf A_X^1,\mathcal V_i)=0\)
by Fourier inversion and \(\mathcal R_i(0)=0\). Hence
\(\eps_0(\widetilde W_i,dX)=(-a_i)^{-1}\).
Reciprocity for \(X\) on the generic determinant gives
\(\det\widetilde W_i(T)=\Delta_i l_i=u_i\). The determinant on
constant units is \(\eta_i^{-1}=\zeta_i|_{k^\times}\), by the
constant-unit identity of \S\ref{loc:punctures} applied to the
determinant at zero and infinity. Its principal-unit restriction
is trivial since its slope is at most \(s_i/n_i<1\). This also holds
for \(\zeta_i|_{1+T\OO_F}\), since \(v_{E_i}(t_i)=n_i>s_i\).
Thus the determinant agrees. Changing \(dX\) to \(dT/T\) gives
\(\eps(\widetilde W_i,dT/T)=-u_i/a_i=-e_i\).
After removing positive Fourier weight, normalize each block by
the unramified sign \(-1\). It has standard phase \(e_i\) and uniformizer
determinant \(u_i\), since \(s_i\) is odd and \(n_i\) is even.
For the quartic these two conditions uniquely match
Proposition~\ref{prop:odd-arithmetic-basic} on its
underlying Fourier block, as \(\gcd(4,3)=1\).

The Swan-one quadratic block, with this sign, is
\(\rec_{2,F}(\tau)\) by
Lemma~\ref{lem:quadratic-fourier-normalization}.

For the product write \(h_{12}=G((\eta_1\eta_2)^{-1})\).
At \(X=0\) the tensor stalk is \(U_1\otimes U_2\).
Its factor cancels the corresponding term in the zero-extension
epsilon of the generic tensor. The three remaining terms, including
any additional invariant of \(L_1\otimes L_2\), have product
\[
 Z=\Delta_1\Delta_2(-a_2)^{s_1}(-a_1)^{s_2}l_1l_2h_{12}
   =u_1u_2 a_2^{s_1}a_1^{s_2}h_{12}.
\]
This uses multiplicativity of \(\eps_0\) in the generic
Grothendieck group and the closed-stalk correction.
On the other side of Fourier inversion, at \(b=\infty\) the
tame product gives \(h_{12}/(a_1a_2)\). Parseval on the two
affine lines identifies the compact cohomology of the Fourier
tensor with that of the input tensor, up to the positive Tate
twist. With \(dX=T^{-1}dT/T\) and \(n_i=s_i+1\), the
identity \eqref{eq:loc-line} gives
\[
 \eps(W_1\otimes W_2,dT/T)
  =\eps_0(\theta_1\theta_2,db)
       \frac{u_1^{s_2}u_2^{s_1}}{a_1^{n_2}a_2^{n_1}} .
\]
Both unramified normalization signs cancel in the tensor.

At \(b=0\) both fields are the same \(b\)-trait. The ordinary
coefficient of the product is \(P=\beta_1+\beta_2\), of valuation
\(-3\). The odd centred Tate formula gives
\(\eps_0(\theta_1\theta_2,db)=\prod_i\zeta_i(b/P)\):
both labels combine with the single Artin--Schreier character
of \(P\), whose value at \(P\) is one and whose value at \(b\)
cancels the additive central phase.

For \(i\ne j\) set \(t=t_i\), \(v=b/\ell_j\), and prepare
\(T_j(v)+t=U_j(v,t)P_j(v,t)\), with \(P_j\) monic of degree
\(n_j\). Taking the norm over \(T_j(V)=t\) gives
\(F_j(\beta_i)=t^{-n_j}\ell_j^{n_j}P_j(v,t)\), with multiplicities
for inseparable fields as well. Since
\(P=b(t+T_j(v))/(tT_j(v))\), this yields exactly
\[
 \frac{bF_j(\beta_i)}{P}
    = b^{n_j}t_i^{1-n_j}\frac{A_j(v)}{U_j(v,t_i)} .
\]
Here \(U_j(v,0)=A_j(v)\); the unit quotient has depth at least
\(n_i>s_i\). Moreover \(a_i^{n_j}=\zeta_i(b)^{n_j}\) since the
Artin--Schreier factor squares to one. Substitution proves the
endpoint
\[
 \eps(1/2,W_1\otimes W_2,dT/T)=
 \zeta_1(F_2(\beta_1))^{-1}\zeta_2(F_1(\beta_2))^{-1}.
\]
The distinct slopes give tensor Swan \(6\), hence the spectral
factor \(q^{6(1/2-z)}\) in \eqref{rev-odd-eq-14-1}.
\end{proof}

\subsection{Scalar twists of a ramified quadratic test}

\subsubsection{Change of tame parameter in the odd Fourier block}
\label{rev-section-B19}\label{rev-odd-tame-pullback}

We record the component form of Lemma~\ref{rev-odd-pullback-sign}.
It also applies at the finite-zero input of Swan $s=n-1$.
Take an even rank $n$, odd $s\ge n-1$ prime to $n$, and
$t=t(u)$ of order $n$, $b=\ell u^{n-s}$, $\beta=b/t$.
Use the odd Fourier input $\theta=\zeta\AS(-\beta)$ with ordinary
differential $\beta\,db/b$ on $U^{(s+1)/2}$ and the absolute-trace
residue character. For the change $T=A z^m$ of odd degree $m$, put
\[
 g=(m,n),\quad m'=m/g,\quad n'=n/g,\quad
 s'=m's,\quad D=s'-n'.
\]
For $m=1$ the change just rescales the coordinate. Suppose $ms>n$.
Each component of $t(u)=A z^m$ gives a block of rank $n'$ and Swan
$s'$ over its residue extension, with the same coefficient $\beta$
and the norm pullback of $\zeta$ up to an unramified sign.
Over the original residue field one takes unramified induction on
each component. We give details since the separate components must
account for the whole restriction.

Over splitting constants take $u=a_i v^{m'}$,
$z=z_i(v)=A_i v^{n'}(1+O(v))$ on a component. The $g$ values
$A_i^{m'}/a_i^{n'}$ are the distinct $g$-th roots of
$([u^n]t)/A$, by extracting odd roots of principal units.
Each parametrization can be made over its component residue field
since $(m',n')=1$. Put $b'_i=z_i\beta$ of pole degree $D$.
The pullback of the old label is ordinary on $U^{(s'+1)/2}$,
since in the norm to the old field the trace has depth at least
$\lceil(s'+1)/(2m')\rceil=(s+1)/2$, and nonlinear terms have
depth $>s$. Here $dt/t=dz_i/z_i$, including when both vanish.

For clarity, the two-kernel calculation of
Lemma~\ref{rev-odd-pullback-sign} can use affine coordinates in the
two inverse variables. At the centre $v=v_*$ write
$u_* = a_i v_*^{m'}$, $z_*=z_i(v_*)$, $\tau=v_*^{s'/2}$,
clearing the half power by a radicial change. Set
\[
 u^{-1}=u_*^{-1}(1+\tau Y),\qquad X=z_*^{-1}(1+\tau W).
\]
In the phase $b(u)X^m/A-b'_i(v_*)X$ the two central arguments
are $\beta(u_*)$. The terms linear in $W$ cancel each other,
and the linear $Y$ term cancels that of $\theta$. For
$C_*=\overline{v_*^{s'}\beta(u_*)}$ the special plane has sheaf
\[
 \AS_\Psi\left(C_*
  \left[YW+(n/2)Y^2+((m-1)/2)W^2\right]\right).
\]
Indeed the ordinary midpoint contributes $\lfloor s/2\rfloor$
to the $Y^2$ coefficient and the kernel contributes
$\binom{s-n}{2}$, with sum $n/2$ in characteristic two.
This includes $s-n=-1$. The $W^2$ coefficient is $\binom m2$.
All higher terms vanish at specialization. Translation as in
Lemma~\ref{rev-odd-pullback-sign} and the splitting of
Lemma~\ref{rev-odd-chart} give a Tate line times the sign
$\Psi((n/2)((m-1)/2))$ over the component residue field, with
$\Psi$ extended by trace. The character at the stationary centre is the norm
pullback of $\theta$. Restoring $\AS(\beta)$ recovers the
pullback of $\zeta$.

The new inverse slope is $s'/D>1$, excluding finite-point and
tame contributions. The old finite-zero case has no additional
wild summand at physical infinity. The nonzero map given by
induction from each centre is injective since $(s',D)=1$ and
its source is pure of that slope and rank $D$. To distinguish
the images, write $p_i=p a_i^{-s}$, $p=[u^{-s}]\beta$.
In a uniformizer $w$ with $b'_i=w^{-D}$, the $D$-th power
of the top ordinary coefficient is
\[
 p_i^D(A_i p_i)^{-s'}
     =p^{-n'}(a_i^{n'}/A_i^{m'})^s .
\]
These values are distinct since $(s,g)=1$. Thus the tame
inducing orbits are disjoint on inertia. Their ranks sum to
$gD=ms-n$, the whole inverse rank. The calculations over the
component residue fields therefore give precisely the asserted
unramified inductions. Fourier inversion cancels the Tate line.
For normalized blocks one multiplies the midpoint sign by the
ratio of the new and restricted old normalizing signs.
For any of the even ranks here the sign for $s>n$ is
$-\delta_{s-n,k}$ after removing the positive Fourier weight.
Indeed in the proof of
Lemma~\ref{lem:even-rank-fourier-normalization} the determinant
sign $(-1)^{s-(s-n)}$ is one, the raw standard phase is
$(-1)^{s-n}\delta_{s-n,k}$ times the desired phase, and the
unramified exponent $s$ is odd. This gives $-1$ at rank six
and Swan seven, and $-\delta_{D,k_i}$ for a component over its
residue field $k_i$. For $s=n-1$ the original sign is $-1$.
More explicitly, on a component of residue degree
\(f=[k_i:k]\) the sign on a uniformizer is
\[
 (-1)^{f-1}\delta_{m',k_i}.
\]
Indeed \(\delta_{s-n,k}^f=\delta_{s-n,k_i}\), also
for \(s-n=-1\). In
\(D=m'(s-n)+n'(m-1)\), the shift divided by four
has parity \((n/2)((m-1)/2)\) since \(g\) is odd.
The same cancellation as in Lemma~\ref{rev-odd-pullback-sign}
leaves \(\delta_{m',k_i}\) and the ratio of the two minus
signs, one raised to the power \(f\). Constant extension alone
therefore changes the normalization by \((-1)^{f-1}\).

\subsubsection{Even scalar twists of the quadratic test}\label{rev-odd-even-pair}\label{rev-section-B20}

\begin{proposition}[Even scalar twists in the remaining range]\label{rev-odd-even-pair-result}
Let the scalar Swan \(h\) be even and satisfy \(\max(s/4,r/2)<h<2\min(s/4,r/2)\). Then the complete local factors of the scalar-twisted quartic--quadratic pair agree.
\end{proposition}
\begin{proof}

We use \(n_1=4,n_2=2,\ s_1=s,s_2=r,\ e_i=s_i-n_i\).
It remains to treat even \(h\ge2,\ \max(s/4,r/2)<h<
2\min(s/4,r/2)\); all four wild Fourier slopes in \S\ref{rev-odd-fourier-pair} are
greater than one. Put \(L=h-1\). Transfer scalar tame and unramified
parts to the original odd source; below \(\chi(T)=1\) and its tame
restriction is trivial. We use the absolute-trace \(\Psi\), restoring other
additive characters by the determinants. All factors considered
below are their unitary phases at the central point. The Fourier shift
is \([1]\); its positive weight does not change such phases.

We use the wild Fourier inputs, labels, coefficients and tame complements
of \S\ref{rev-odd-fourier-pair}, denoted by
\[
 \begin{gathered}
 E_i=k((u_i)),\qquad t_i=T_i(u_i),\qquad b_i=\ell_i u_i^{-e_i}=t_i\beta_i,\\
 \theta_i=\zeta_i\AS(-\beta_i),\qquad
 \widehat{\mathcal R}_i|_\infty=\nu_iW_i\oplus K_i,\\
 R_i=\mathcal R_i|_\infty,\qquad D_i^{\rm tame}=\mathcal R_i|_0 .
 \end{gathered}
\]
Here \(\nu_i\) is the normalization sign computed in Theorem~\ref{rev-odd-fourier-pair-result}. Set
\(F_i(Y)=N_{E_i/F}(Y+\beta_i)\),
\(a_i=T_i(u_i)/u_i^{n_i}|_{u_i=0}\),
\(\mathfrak c_i=a_i^{e_i}\ell_i^{n_i}\),
\(U_i=\det W_i(T)=\zeta_i(t_i)\), and
\(\alpha_i=\zeta_i|_{k^\times}\).

Take the canonical ordinary coefficient \(C(z)=\sum_{h/2<j\le h}
c_jz^{-j}\) for \(\chi\). Put \(B(z)=z C(z)\),
\(\mathcal D(z)=zB'(z)/B(z)\), \(K=k((z))\) over the field at
\(b=\infty\) via \(b=B(z)\), and \(\eta=\chi_z{\rm AS}(C(z))\).
\eqref{rev-odd-eq-10-1} gives the local wild Fourier transform of \(\chi\) as
\({\rm Ind}_{K/B}(g_\chi\eta)\), where \(g_\chi\) has unramified phase
\(-G^{(-1)^{h/2-1}}\). The finite Gauss factor satisfies
\(G^8=1\); it is retained in the transforms. The ordinary differential
of \(\eta\) is \(dB(z)/z\). The map \(B\) is tame of degree \(L\).

Lemma~\ref{lem:even-scalar-fourier-transport}, with \(n=n_1\),
gives the transformed first type and full label
\(\beta'_1,\zeta'_1\) of \eqref{rev-odd-eq-20-1}, and the
induced wild and tame transforms in \eqref{rev-odd-eq-20-2}.

Apply the tame norm calculation of
Proposition~\ref{prop:local-quadratic-dominant-scalar} to
\[
 M=K\otimes_B E_2,\qquad
 \mathcal A=E_1\otimes_{k((1/b_2))}E_2,\qquad
 b_2=B(z)=B(t_1)+b_1=B(t').
\]
Here the type over each component of \(M\) is quartic.
For \(f=e_2\) and \(g=\gcd(f,L)\), use the indices \(f/g,L/g\)
over \(K,E_2\) and sum with residue degrees of total \(g\).
With the residue trace for \(dz/z\), the pullbacks give
\[
 \begin{gathered}
 \Lambda=\eta(z)\theta_2,\qquad
 \beta'_1+H=\mathcal D(z)P_0,\\
 H=\mathcal D(z)(\beta_2+C(z)),\quad P_0=b_2(1/t_1+1/t_2).
 \end{gathered}
\]
The Swan of \(\Lambda\) is odd. Indeed \(f=r-2\) and \(L=h-1\)
give \(rL-hf=2h-r>0\), so
\[
     (s/4)f/g<hf/g<rL/g=\Sw\Lambda .
\]
Theorem~\ref{rev-odd-fourier-pair-result} and
Lemma~\ref{rev-odd-pullback-sign} give the norm pullback of the
quartic label up to the unramified sign checked below.
The scalar comparison of Theorem~\ref{rev-odd-scalar-comparison} for this odd quartic
over the component applies at every scalar Swan. Since the new
scalar Swan is odd, its fourth power of the centred Tate factor
cancels its fourth scalar field-value denominator. Thus its epsilon
for the logarithmic differential is
\[
  (\zeta'_1\cdot\Lambda)(\mathcal D P_0)^{-1}
                \Psi{\rm Res}\,\beta'_1\,dz/z
\]
with constituent field norm/trace pullbacks understood.
The tame base-change sign on the quartic label has even exponent:
the scalar centre has quartic-type valuation \(-4\Sw\Lambda\).
It also has even exponent on every scalar determinant argument.

To return to \(db=B(z)\mathcal D(z)\,dz/z\), the required determinant is the product label \(\zeta'_1\Lambda\) evaluated
on \(B(z)\mathcal D(z)\), again with the norm convention. Direct
substitution in \eqref{rev-odd-eq-20-1} gives, on \(\mathcal A\),
\[
       \zeta'_1\,\Lambda=(\zeta_1\chi_{t_1})\zeta_2\,{\rm AS}(P_0).
\]
The AS value of \(P_0\) on itself is one, and its value on \(b_2\)
adds \({\rm Res}\,P_0\,db_2/b_2\).
Together with the displayed standard additive term this leaves
\({\rm Res}(\beta_2+C(z))\,db_2/b_2\), which descends to \(M\)
and is repeated in even degree four. Its traced sum is zero;
on each reduced field component, pullback multiplies the residue
by its ramification index. After the residue-field trace and the
local Artinian length, the total multiplier is the algebra degree
four. This also covers purely inseparable components: a vanishing
pulled-back differential has the same zero residue as its even
ramification multiplier. All induction constants for the odd tame
components at \(db\) are one by \S\ref{rev-odd-fourier-pair}, including the unramified
residue steps. As in the proof of
\eqref{eq:quadratic-even-calibration-3}, the order of \(db\)
is \(-fL/g-1\) on a component. The exponent per dimension
is \(rL/g-fL/g=n_2L/g\). Summing with residue degrees gives
the exponent \(n_1 n_2 L\) of \(g_\chi\) in
\eqref{rev-odd-eq-20-2}. Thus its
phase disappears since \(G^8=1\), and the old sign \(\nu_1\)
also disappears at this even exponent. The wild part of the geometric
answer at \(b=\infty\) is exactly
\begin{equation}\label{rev-odd-eq-20-3}
         \mathcal F=[(\zeta_1\chi_{t_1})\zeta_2](b_2/P_0),
\end{equation}
where the two evaluations use norms from \(\mathcal A\) to their
respective fields.

To account for the origin stalks, tame terms and all global constants,
use \(e_X,e_b\) for zero-extension local factors at infinity with
\(dX,db\), respectively. Put \(k_i=\det K_i\),
\(\kappa_i=\eps_0(D_i^{\rm tame},dT)\); \S\ref{rev-odd-fourier-pair} gives
\(k_i(T)=(-1)^{e_i}\kappa_i\) and
\(k_i|_{k^\times}=\alpha_i^{-1}\).
Let \(A_2=e_X(W_2\chi)\), \(D_j^*=\beta_j+C(t_j)\) and
\(P_j=N_{E_j/F}D_j^*\).

Since \(n_2=2\), the scalar calibration
\eqref{eq:quadratic-even-calibration-4} in the proof of
Proposition~\ref{prop:local-quadratic-dominant-scalar}
applies to the unchanged second factor. In the present notation it is
\begin{equation}\label{rev-odd-eq-20-4}
 Z_2:=e_b\big({\rm Ind}_{M/B}(g_\chi\Lambda)\big)
                      =A_2\alpha_2(c_h).
\end{equation}
The raw sign on \(W_2\) still has even exponent \(n_2(h-1)\).

Use the two affine lines in the proof of
Proposition~\ref{prop:local-quadratic-dominant-scalar} with
\(\mathcal V=\widehat{\mathcal R}_1\mathcal X\), where
\(\mathcal X\) is the finite-unit sheaf of \(\chi\).
Here \(\mathcal V\) has rank \(s\) and pure slope \(h\) at
infinity since \(h>s/4\). Thus its inverse transform
\(\mathcal H\) is lisse on the finite line. The only wild
contribution at \(b=\infty\) comes from \(X=\infty\).
The tame determinant computation proving
\eqref{eq:quadratic-even-calibration-5} uses only \(k_1=\det K_1\)
and the degree \(n_2=2\), so it applies with \(n_1=4\):
\[
 k_1\bigl(N_{M/K}(B/(\beta_2+C(z)))\bigr)
       =k_1(\mathfrak c_2)k_1(T^{-n_2}/P_2).
\]
The \(g_\chi\)-factors are already included in \(Z_2^{e_1}\).
Consequently
\begin{equation}\label{rev-odd-eq-20-5}
       e_b(\mathcal H R_2)
       =\mathcal F Z_2^{e_1}k_1(\mathfrak c_2)k_1(T^{-n_2}/P_2).
\end{equation}

We apply the origin-stalk and product-formula cancellation proving
\eqref{eq:quadratic-even-calibration-6}, now with
\(n_1=4\), \(s_1=s\), and \(e_1=s-4\).
The changed finite stalk has
\[
 \operatorname{rank}\mathcal H(0)=sL,\qquad
 \det\mathcal H(0)=(-1)^{sL}e_X(W_1\chi)e_X(K_1\chi).
\]
The sign on \(W_1\chi\) has exponent \(4(h-1)\). In the tensor
with \(\widehat{\mathcal R}_2\) the two signs have respective
exponents \(4r(h-1)\) and \(2s(h-1)\), since the twist dominates
both slopes. All are even.
Put \(x_\chi=T^{-1}/C(T)\). As in the proof of
Proposition~\ref{prop:local-quadratic-dominant-scalar}, the tame
variation with \(V=W_1\) supplies \(k_2(x_\chi)^4\), since
\(s/4<h\). This agrees with \(k_2(T^{-4}/P_1)\) as
\(P_1/C(T)^4\) is principal. With the tame block the combined
power is \(k_2(x_\chi)^{4+e_1}=k_2(x_\chi)^s\).
Its uniformizer contribution cancels
\((-1)^{sLf}\kappa_2^{sL}\). The ratio \(Z_2^{e_1}/A_2^{e_1}\)
then leaves exponent \(e_1-s=-4\) on \(\alpha_2(c_h)\).
Using \eqref{rev-odd-eq-20-4}--\eqref{rev-odd-eq-20-5} and restoring
\(dT/T\) therefore gives
\begin{equation}\label{rev-odd-eq-20-6}
 \eps(W_1W_2\chi,dT/T)
   =\mathcal F\,U_1^{n_2}U_2^{n_1}
                    \alpha_1(\mathfrak c_2)^{-1}\alpha_2(c_h)^{-n_1}.
\end{equation}

To apply reciprocity at the endpoints, first put \(D_1^*=\beta_1+C(t_1)\).
Then \(b_2=t_1D_1^*\), \(P_0=D_1^*(1+t_1/t_2)\).
The \S\ref{rev-odd-fourier-pair} norm calculation for the odd tame map \(b_2=\ell_2u_2^{-f}\)
gives
\[
 N_{\mathcal A/E_1}(b_2/P_0)
   =\mathfrak c_2\,t_1^{-n_2}/F_2(D_1^*)\cdot(1+O_{E_1}(t_1/b_2)).
\]
Here the last error is of depth at least \(n_1 h\).
The \(\zeta_1\chi_{t_1}\) kills it, since \(n_1h>s\), and
\(N_{E_1/F}(1+T^h O_{E_1})\subset U_F^{h+1}\) by the even
ramification-index trace.

For the second norm, the monic-resultant interchange proving
\eqref{eq:quadratic-even-calibration-7} applies with
\(n=n_1=4\) and \(N=nL\). With
\(t=t_1(v)=v^nA(v)\), \(V=1/(b_1+B(t))=v^NA_V(v)\),
\(z=t_2\), and \(y=1/b_2\), its unit correction satisfies
\[
 J(z,0)=J(0,y)=A_V(0)^n/A(0)^N=c_h^{-n},
\]
because \(V\sim t^L/c_h\). Thus
\[
 N_{\mathcal A/E_2}(b_2/P_0)=
       c_h^{n_1}t_2^{-n_1}/F_1(D_2^*)\cdot(1+O_{E_2}(t_2/b_2)).
\]
This last error has depth at least \(s_2\); \(\zeta_2\) kills it by
its ordinary law and even residue trace. The monic identities
keep all inseparable multiplicities. Substituting the two norms
in \eqref{rev-odd-eq-20-3} cancels every constant in \eqref{rev-odd-eq-20-6}, giving
\begin{equation}\label{rev-odd-eq-20-7}
  (\zeta_1\chi_{t_1})(F_2(D_1^*))^{-1}\,
                 \zeta_2(F_1(D_2^*))^{-1}.
\end{equation}
To identify the analytic endpoint quotient in
Sections~\ref{rev-odd-endpoints} and~\ref{rev-period-calc-8}, substitute
the high scalar quadratic standard factor. Its scalar contribution,
before cancellation, is
\(\eps(\chi)^8\chi(N_{\mathcal B/F}(1+\gamma/C))^{-1}\)
on the original fibre product \(\mathcal B=E_1\otimes_F E_2\),
with \(\gamma=\beta_1+\beta_2\). The even Tate
middle phase satisfies \(G^8=1\), hence
\(\eps(\chi)^8=\chi(C)^{-8}\); the product is exactly
\(\chi(N_{\mathcal B/F}(C+\gamma))^{-1}\). This is the scalar
norm in \eqref{rev-odd-eq-20-7}.

For unitary input \eqref{rev-odd-eq-20-7} is the root number. The dominant scalar has
break \(h\), so its rank-eight tensor has Swan \(8h\) and spectral multiplier
\(q^{8h(1/2-z)}\). The determinant gives additive-character transport.
Unramified twists restore arbitrary unramified values. The proof uses \S\ref{rev-odd-even-scalar}'s even Fourier
induction, the wild normalization of Theorem~\ref{rev-odd-fourier-pair-result}, and the scalar
factor of the odd quartic over each tame component.

\end{proof}

\subsubsection{Descent in the odd scalar Swan conductor}\label{rev-odd-as-descent}

\begin{proposition}[Quadratic descent for odd scalar twists]\label{rev-odd-as-descent-result}
In the remaining scalar-dominant range of Proposition~\ref{rev-odd-boundary-result}, comparison at an odd scalar Swan reduces to comparison at smaller scalar Swans for odd quartic and quadratic types with the same respective Swan conductors.
\end{proposition}
\begin{proof}

Let \(W_1,W_2\) be the normalized odd Fourier blocks of ranks \(4,2\),
Swans \(s_1=s,s_2=r_0\) from the positive-slope tensor calculation.
Put \(v=\max(s/4,r_0/2)\). By Proposition~\ref{rev-odd-boundary-result}
the remaining odd scalar Swan \(h\) satisfies
\[
 v<h<\min(s/2,r_0).
\]
Thus \(h\ge3\), since \(h=1\) would force \(1<r_0<2\).
In particular \(r_0\ge5\) and \(s>2h\), so both original slopes
exceed one. First take a quadratic character \(\chi\) of Swan \(h\).
A ramified quadratic character has odd positive Swan by the
Artin--Schreier description. Write the given residue character as \(\Psi_{\rm abs}(\kappa x)\)
with \(\Psi_{\rm abs}\) the absolute-trace character. Replacing each
\(b_i,\beta_i\) by \(\kappa b_i,\kappa\beta_i\) gives the identical
inducing character and Fourier kernel when using \(\Psi_{\rm abs}\).
The unramified normalizing sign is unchanged, and the physical epsilon
factors transform by the matching determinants. Thus throughout the
calculation use \(\Psi(x^2)=\Psi(x)\) and keep the given \(T\).

To compare the two field maps using the same formal parameter, first use an
unramified quadratic twist to arrange \(\chi(T)=1\); the scalar twist on either
side is restored by the common tensor Swan \(8h\). For the resulting
quadratic extension \(L/F\), local reciprocity gives a uniformizer \(z\)
with \(N_{L/F}z=T\). The embedding is \(T=T_L(z)\),
where \(z^2+p(T)z+T=0\) and \(v_F(p)=(h+1)/2\) by the different
(or the elementary Artin--Schreier uniformizer calculation).
Since \(z\) and its conjugate differ by \(p(T)\), the different
exponent is \(v_L(p(T))=h+1\). Then \(z/p(T)\) satisfies the
Artin--Schreier equation with right side \(a=T/p(T)^2\).
We apply the restriction and norm calculations in the proof of
Lemma~\ref{lem:quadratic-scalar-as-descent} with
\((n_1,n_2)=(4,2)\). We use the physical map \(T=T_L(z)\) for
restriction and the radicial map \(T=z^2\) for the old labels.
With \(Q=z^2/T_L-1\), \(D_Q=zQ'\), \(D=zT_L'/T_L\),
\eqref{eq:quadratic-as-coefficients} gives
\begin{equation}\label{rev-odd-eq-as-coefficients}
 c=1/{D_Q}(z)^2\in k((z^2))=F,\quad c-a\in O_F,\qquad
 C'=z/p(z^2),\quad C'-Q/{D_Q}^2\in O_L .
\end{equation}
Both slopes lie strictly between \(1\) and \(h\).
For the odd degrees \(d_i=s_i-n_i\) write \(u=v^2\),
\(z_0=\sqrt{t(v^2)}\), \(\beta_0=\sqrt{\beta(v^2)}\);
\(\flat\) denotes pullback by the radicial norm.
By \eqref{eq:quadratic-as-restricted} the restricted data are
\begin{equation}\label{rev-odd-eq-as-restricted}
 \beta'=\beta_0+\beta_0^2 {D_Q}(z_0),\quad b'=z_0\beta',\qquad
 \zeta'=\zeta^\flat\,{\rm AS}(\beta_0^2 Q(z_0)).
\end{equation}
In particular the correction has pole at most \(2s_i-n_i h<s_i\),
the ordinary law holds on \(U^{(s_i+1)/2}\), and the normalization
retains the full Frobenius value. The slopes are distinct since
\(s\) is odd. Thus the positive-slope tensor calculation applies
over both fields.

Put \(x_i=\beta_{0,i}\), \(x=x_1+x_2\), \(S=1+D_Q x\),
\(\gamma=\beta_1+\beta_2\), \(\mathcal B=E_1\otimes_F E_2\).
The new centre is \(xS\). Under the coefficientwise Frobenius
isomorphism of the two multiplication algebras it goes to
\(\gamma(1+\gamma/c)\). In the norm computation of Lemma~\ref{lem:quadratic-scalar-as-descent} the
differential contributes \(\zeta_i(D^2)^{n_j}\), cancelling the
normalization by \(c^{n_j}\) since \(D^2c\in U_F^h\). The residue
difference is a sum of one-field forms with multiplicities
\(n_2=2\) and \(n_1=4\), including the Artinian lengths. Both
vanish in characteristic two. Thus the two Artin--Schreier terms
give precisely the evaluation of \(\chi\) on the norm of
\(1+\gamma/c\).

Finally \({\rm Ind}_{W_L}^{W_F}1=1\oplus\chi\); its induction constant
to the eighth power is one. Divide the epsilon over \(L\), for the
trace-pulled \(dT/T\), by the known untwisted tensor epsilon over
\(F\). The above field and AS terms give
\begin{equation}\label{rev-odd-eq-as-phase}
 \eps_F(1/2,W_1W_2\chi,dT/T)
 =\left(\prod_i\zeta_i(N_{\mathcal B/E_i}(c+\gamma))^{-1}\right)
     \chi(N_{\mathcal B/F}(1+\gamma/c))^{-1}.
\end{equation}
For a quadratic character \(\eps_F(\chi)^8=\chi(c)^8=1\)
in unitary phase. Substituting the rank-two high scalar GJ formula
into the scalar-dominant analytic ratio of \S\ref{rev-odd-endpoints}/\S\ref{rev-period-calc-8} gives \eqref{rev-odd-eq-as-phase}
directly: \(g_{\beta_2+c}(\beta_1)\) and \(f_{\beta_1+c}(\beta_2)\)
are precisely the two norms and their common norm is the resultant
on \(\mathcal B\). The spectral exponent is \(8h\).

Now let \(\phi\) be any scalar of odd Swan \(h\) in this range.
We factor \(\phi=\chi\eta\) so that \(\chi\) is quadratic of Swan
\(h\), \(\chi(T)=1\) and \(m=\Sw(\eta)<h\).
For this choose
\[
 j=\begin{cases}
     \lfloor v\rfloor+1,&2\Sw(\phi^2)<v,\\
     h,&2\Sw(\phi^2)>v .
    \end{cases}
\]
Equality is impossible since \(v\) is nonintegral.
In either case \(\phi\) kills
\(U_F^j\cap(F^\times)^2=(U_F^{\lceil j/2\rceil})^2\).
In the first case this follows from the bound on \(\phi^2\), and
in the second from \(2\lceil h/2\rceil=h+1\).
Thus \(\phi|_{U_F^j}\) extends by linearity to the elementary abelian
quotient \(F^\times/((F^\times)^2 U_F^{h+1})\), with value one
at \(T\) by valuation parity. This gives the required \(\chi\), so
we can use the same choice of \(L,z\) as above. In particular \(m<j\).

If \(m<v\), transfer \(\eta\) to the block of slope \(v\) by
\S\ref{rev-odd-covariance} and its rank-two counterpart. Applying
\eqref{rev-odd-eq-as-phase} to the resulting pair proves the comparison.
This includes both \(2\Sw(\phi^2)<v\) and \(h-1<v\).
Since \(m\) is integral, only \(m>v\) remains.

For \(m>v\) the predicted formula satisfies quadratic induction.
Define for each dominant scalar
\(\eta\) of ordinary coefficient \(d\)
\[
 \mathcal E_F(\eta)=\eps_F(\eta)^8
 \left(\prod_i\zeta_i(N_{\mathcal B/E_i}(d+\gamma))^{-1}\right)
        \eta(N_{\mathcal B/F}(1+\gamma/d))^{-1}.
\]
This is the high analytic \S\ref{rev-odd-endpoints}/\S\ref{rev-period-calc-8} formula after insertion of the
rank-two scalar GJ formula; in particular it retains the scalar
Gauss phase. For \(L\) use the transformed types \eqref{rev-odd-eq-as-restricted} and the trace-pulled differential. We have
\begin{equation}\label{rev-odd-eq-as-induction}
             \mathcal E_L(\eta\circ N_{L/F})
                 =\mathcal E_F(\eta)\,\mathcal E_F(\eta\chi).
\end{equation}
To check it, take the elements $c,{D_Q},Q,C'$ defined in \eqref{rev-odd-eq-as-coefficients}, and take \(d+c\) as the
ordinary coefficient of \(\eta\chi\): on the ordinary subgroup for
the larger \(h\), both characters are additive with their respective
coefficients, and \(v(d)>v(c)=-h\). Since \(m<h\), the
full character identity \eqref{eq:quadratic-as-scalar-pullback}
applies, including on constants and on \(z\). Thus
\[
 \eta\circ N_{L/F}=\eta^\flat\,{\rm AS}(d(z^2)Q(z)),\qquad
 d_L=l+{D_Q} l^2,\quad l=\sqrt{d(z^2)} .
\]

The determinant-and-residue calculation proving
\eqref{eq:quadratic-as-induction} applies with
\((n_1,n_2)=(4,2)\). Indeed, for \(w=x_1+x_2+l\), the new
centre is \(w(1+D_Qw)\). Semilinear squaring gives the two old
centres \(d+\gamma\) and \(1+(d+\gamma)/c\), and the
type-label normalizations cancel since
\(\zeta_i(cD^2)^{n_j}=1\). The radicial scalar factor gives
the norm of
\((1+\gamma/d)(1+\gamma/(c+d))\), as in that calculation.

Here the one-field residue terms have multiplicities \(2\) and
\(4\), and the additional scalar term has multiplicity \(8\);
all vanish in characteristic two. The extra constant evaluated
by the auxiliary quadratic \(\chi\) is now an eighth power.
The scalar determinant \(\eta_L(D)^8\), where
\(\eta_L=\eta\circ N_{L/F}\), is removed together with
\(\eps_L(\eta_L)^8\), while the phases at both scalar conductors
are retained by the exact induction identity
\[
 \eps_L(\eta_L,\psi_L)^8
   =\eps_F(\eta)^8\eps_F(\eta\chi)^8.
\]
These are the rank-dependent changes in the proof of
\eqref{eq:quadratic-as-induction}, and they prove
\eqref{rev-odd-eq-as-induction}.
The projection formula and the induction law of
Lemma~\ref{lem:local-factor-covariance} give the same factorization for
the Weil epsilon factors. Thus deciding the
odd-\(h\) comparison is reduced to two comparisons at \(m<h\) (same
residue field, the same pair Swans), one with \eqref{rev-odd-eq-as-restricted} as its input.
Each further odd scalar step strictly decreases the Swan conductor.
The descent stops in the ranges already treated or at an even scalar
Swan conductor, covered by Proposition~\ref{rev-odd-even-pair-result}.

\end{proof}

\begin{theorem}[Quadratic comparison on the odd scalar-twist orbits]
\label{rev-odd-quadratic-comparison}
Let $\pi$ be in the scalar-twist orbit of an odd minimal quartic
type and let $\Sigma$ be its normalized Fourier parameter, extended
to that orbit by scalar twisting. Then \eqref{eq:matching-relation}
holds for each quadratic supercuspidal, whether induced from the
unramified quadratic field or a scalar twist of a minimal ramified
type. Together with Theorem~\ref{rev-odd-scalar-comparison} this
gives both identities for every generic test of rank one or two.
\end{theorem}
\begin{proof}
Take a minimal quartic representative of odd Swan $s$.
Proposition~\ref{rev-odd-endpoints-result} gives the unramified
quadratic types and the integral for every scalar-minimal ramified
type. For a minimal ramified test of odd Swan \(r\),
Proposition~\ref{rev-odd-boundary-result} gives the arithmetic
comparison if \(4r<s\) or \(r\ge s\).
Otherwise \(s/4<r<s\), since \(4r=s\) is impossible for odd \(s\).
If \(s>4\) and \(r>2\),
Theorem~\ref{rev-odd-fourier-pair-result} gives the same endpoint
factor as the compact integral.
The only remaining pair is \((s,r)=(3,1)\): if \(r\le2\), oddness
gives \(r=1\) and \(1<s<4\), while if \(s\le4\), the inequalities
\(0<r<s\) with \(s,r\) odd again force \((s,r)=(3,1)\).
Proposition~\ref{rev-odd-three-one-result} gives this last comparison.
Thus every minimal ramified test is covered.

For a scalar twist of this minimal quadratic test, write $h$ for
the scalar Swan and $(\alpha,b)=(s/4,r/2)$ for the two breaks.
If $h<b$ the test is still minimal of Swan $r$. If $b<h<\alpha$,
transfer the scalar to the minimal odd source by
Proposition~\ref{rev-odd-covariance-result}. Neither break is an
integer, so the only other possibility is $h>\max(\alpha,b)$.
Proposition~\ref{rev-odd-boundary-result} leaves
$\max(\alpha,b)<h<2\min(\alpha,b)$, since $2\alpha=s/2$ is not
integral. Proposition~\ref{rev-odd-even-pair-result} gives the even
values there. For odd $h$, Proposition~\ref{rev-odd-as-descent-result}
reduces the comparison to smaller scalar Swan over fields with the same
quartic and quadratic Swans. Induction on $h$, simultaneously over
these fields, completes the ramified case.

Transfer any scalar twist of the quartic representative to the test.
The determinant computation and the distinct-rank factor formulas
of Lemma~\ref{rev-all-normalizations} now give the assertion for all
spectral parameters, additive characters, duals and generic tests.
\end{proof}

\chapter{Irreducible inertia at Swan conductor two}\label{part:swan-two}

At Swan conductor two the inverse Fourier transform already has rank
two. Two residues describe the quartic type up to tame twist. We
recover these residues, then use a quadratic test to determine the
action of Frobenius. Theorem~\ref{rev-even-swan-two-comparison}
combines the construction and the comparison.

\section{The initial Swan-two family and its arithmetic normalization}\label{rev-initial}\runningguide{Part \thepart\quad\S\thesection\qquad The initial Swan-two family and its arithmetic normalization}

\subsection{The Swan-two type and the rank-two Kloosterman parameter}

\begin{definition}[The initial Swan-two datum]
\label{def:swan-two-candidate}
We use the trace coefficient \(\alpha_{\Psi}\in k^\times\) of the fixed
residue character \(\Psi\).  For \(b_2,d_2\in k^\times\), put
\(\alpha_2^2=b_2\), \(\varkappa_2^2=d_2/\alpha_2\), and
\(t_2=\varkappa_2/\alpha_2\).  On \(F[w]\), where \(w^4=T\),
use the chain basis \(e_i=w^i\), with \(e_{i+4}=Te_i\).
Let \(\mathfrak A_2\) be its chain order, \(\frP_2\) its radical,
\(U_{\mathfrak A_2}^j=1+\frP_2^j\), and \(\gamma_2=\alpha_2w^{-2}\).
Here powers of \(w\) also denote their multiplication operators.

The normalized type acts on the space of functions \(k\to\C\).  Define
\[
 \mathsf U_{2,u}f(y)=f(y+u),\qquad
 \mathsf M_{2,v}f(y)=\Psi(\alpha_2vy)f(y),\qquad
 \mathsf H_2f(y)=q^{-1/2}\sum_{x\in k}\Psi(\alpha_2xy)f(x).
\]
For \(z=(z_0,z_1,z_2,z_3)\in k^4\), let
\(h_z=1+X_z\), where \(X_ze_i=z_ie_{i+1}\), and set
\[
 \rho_2(h_z)=
 \Psi\bigl(\alpha_2(z_0z_1+z_2z_3)+
                    \varkappa_2(z_0+z_1)\bigr)
       \mathsf M_{2,z_1+z_3}\mathsf U_{2,z_0+z_2}.
\]
On \(U_{\mathfrak A_2}^2\) use the character
\(1+Z\mapsto\psi_F(\tr_F(\gamma_2Z))\).
Extend to \(J_2=k^\times\langle w\rangle U_{\mathfrak A_2}^1\) by
\[
 \Lambda_2(w)=\mathsf M_{2,t_2}\mathsf H_2,
 \qquad \Lambda_2|_{k^\times}=1,
 \qquad
 \pi^0_{b_2,d_2}=\cInd_{J_2}^{\GL_4(F)}\Lambda_2.
\]

We use the pure quadratic types \(\tau_u\) and parameters
\(\mathcal K_u\) of Definition~\ref{def:quadratic-swan-one-type}.
Let \(\upsilon_1,\upsilon_2\) be the roots of
\begin{equation}
 Z^2+b_2Z+\alpha_{\Psi}^2d_2^2=0.
 \label{eq:swan-two-root-polynomial}
\end{equation}
If both roots lie in \(k\), set
\(S_{b_2,d_2}=\mathcal K_{\upsilon_1}\otimes
\mathcal K_{\upsilon_2}\).  Otherwise set
\(K=k_2((T))\), where \([k_2:k]=2\), and let
\(S_{b_2,d_2}\) be the tensor induction of
\(\mathcal K_{\upsilon_1}\) from \(W_K\) to \(W_F\), with
the ordinary swap of the two tensor factors.

For a tame quasi-character \(\chi\) of \(F^\times\), define
\begin{equation}
 \begin{split}
 \mathfrak e_{b_2,d_2}
  &=\frac{\eps(1/2,(\pi^0_{b_2,d_2})^\vee\times\tau_{b_2},\psi_F)}
      {\eps(1/2,S_{b_2,d_2}^\vee\otimes\mathcal K_{b_2},\psi_F)},\\
 \Sigma_{\pi^0_{b_2,d_2}\otimes(\chi\circ\det)}
  &=S_{b_2,d_2}\otimes\unr_F(\mathfrak e_{b_2,d_2})\otimes\chi.
 \end{split}
 \label{eq:swan-two-candidate}
\end{equation}
Lemma~\ref{rev-even-named-kl-sign} evaluates the ratio, and
Theorem~\ref{rev-even-swan-two-comparison} identifies the resulting
parameters on the entire scalar-twist orbits.
\end{definition}

\subsubsection{The sign and scalar factors of the type}

\begin{lemma}[The initial type and its sign normalization]
\label{lem:swan-two-type-normalization}
The operators in Definition~\ref{def:swan-two-candidate} define an
extended simple type.  Its compact induction \(\pi^0_{b_2,d_2}\) is
irreducible and supercuspidal, is self-dual, and has central
quasi-character trivial on units and equal to \(\Psi(d_2/b_2)\)
at \(T\).  The representation \(S_{b_2,d_2}\) is self-dual and
has this same determinant.  In particular
\(\mathfrak e_{b_2,d_2}\in\{1,-1\}\).
\end{lemma}
\begin{proof}
Multiplication of the representatives \(h_z\), above the prescribed
\(U_{\mathfrak A_2}^2\)-character, has cocycle
\(\Psi(\alpha_2\sum_i z_{i+1}z'_i)\), with cyclic indices.
Polarizing the quadratic expression in \(\rho_2(h_z)\), and using
\(\mathsf U_{2,u}\mathsf M_{2,v'}=
\Psi(\alpha_2uv')\mathsf M_{2,v'}\mathsf U_{2,u}\), gives exactly
that cocycle.  Conjugation by \(w\) rotates \(z\) to
\((z_3,z_0,z_1,z_2)\).  The corresponding changes in the quadratic
and linear expressions are \(\alpha_2uv\) and \(\varkappa_2v\),
where \(u=z_0+z_2\), \(v=z_1+z_3\); these are precisely the
conjugation factors of \(\mathsf M_{2,t_2}\mathsf H_2\).

For its simple-stratum realization, let \(\mathsf P_0\) have
diagonal entries \((0,1,1,0)\) in the chain basis, and put
\(\beta_2=\gamma_2+\varkappa_2w^{-1}\mathsf P_0\).
The operator \(A_2=\beta_2^2+b_2/T\) has leading term
\(\alpha_2\varkappa_2w^{-3}\), with error in
\(\frP_2^{-2}\).  Thus \(TA_2\) has an Eisenstein
characteristic polynomial and generates a totally ramified quartic
field.  An element of the chain order commuting with \(\beta_2\)
modulo that order commutes with \(A_2\) modulo
\(\frP_2^{-2}\); the transitive leading shift by \(-3\)
forces its four diagonal residues to agree.  The even--odd diagonal
idempotent commutes with \(\beta_2\) modulo
\(\frP_2^{-1}\).  These two observations give critical
index \(-1\).

Here is the character at the intervening level. Put
\(E_0=F[w^2]\) and \(P_0'=\frP_2\cap\End_{E_0}(F[w])\).
The minimal approximant \(\gamma_2\) has level two and
\(\beta_2-\gamma_2\in\frP_2^{-1}\).
In the simple-character recursion \cite[Chapter~3]{BK} one has
\(J^1=U_{\mathfrak A_2}^1\) and
\(H^1=(1+P_0')U_{\mathfrak A_2}^2\).
Indeed the degree-one arrows commuting with \(w^2\) are exactly
\(z=(s,t,s,t)\). These include the leading arrow of the field
uniformizer \(TA_2\), so adjoining the principal field units
does not enlarge this group. Take the trivial determinant character
on \(1+P_0'\) for the approximant. It agrees on the intersection
with the ordinary law on \(U_{\mathfrak A_2}^2\), since
\(\Tr_{E_0/F}=0\). The correction by
\(\psi_F(\tr_F((\beta_2-\gamma_2)X_z))\) gives
\(\Psi(\varkappa_2(s+t))\) on these arrows, exactly the scalar
of \(\rho_2\). They form the radical of the commutator pairing
of the displayed cocycle. The translations and modulations
prove irreducibility, giving the required Heisenberg representation.  The leading term of the field uniformizer \(TA_2\) is \(\alpha_2\varkappa_2w\), so its normalizing group is exactly \(J_2\).  The local simple-type
compact-induction theorem applies to its extension \(\Lambda_2\)
\cite{BK}.

There is also a direct intertwining check for this induction.
Allow two data \((\alpha_2,\varkappa_2)\) and
\((\alpha'_2,\varkappa'_2)\), including tame twists.
By the affine Bruhat decomposition, modulo the two first
congruence groups an intertwiner is represented by
\(g e_i=a_i e_{i+d_i}\), with \(a_i\in k^\times\) and
\(a_i,d_i\) periodic modulo four. Indeed the remaining
Iwahori diagonals can be absorbed in the monomial matrix.
An arrow from \(i\) to \(i+2\), repeated periodically, has
nontrivial character as its coefficient varies. Its conjugate
has length \(2+d_{i+2}-d_i\), which cannot exceed two,
since the second type is trivial at grade three. Summation
gives \(d_{i+2}=d_i\) for every \(i\). Comparing the
characters now gives
\(\alpha_2=\alpha'_2 a_{i+2}/a_i\). Applying this twice
forces \(\alpha_2=\alpha'_2\) and \(a_{i+2}=a_i\).

The two displacements have the same parity by bijectivity
on the indices. If unequal, take the pair of arrows of
length one starting at the two indices with smaller displacement,
with common coefficient \(s\). They act by
\(\Psi(\varkappa_2 s)\), whereas their conjugates have
length at least three. Hence the displacements coincide.
Comparing both pairs of arrows now gives
\(\varkappa_2=\varkappa'_2 a_1/a_0
=\varkappa'_2 a_0/a_1\), so \(a_0=a_1\) and the two
parameters agree. Thus \(g\in J_2\). In particular Mackey
decomposition gives a single copy of the inducing representation
on restriction back to \(J_2\). Projection onto this copy
is available by compact averaging modulo the centre.
Every nonzero subrepresentation meets the copy after translation
and projection, by evaluation at the identity. Its translates
span, proving irreducibility. The inducing copy supplies a
nonzero matrix coefficient compactly supported modulo the
centre, giving supercuspidality.

All its operators are real orthogonal.  Moreover
\[
 (\mathsf M_{2,t_2}\mathsf H_2)^2
       =\mathsf M_{2,t_2}\mathsf U_{2,t_2},\qquad
 (\mathsf M_{2,t_2}\mathsf H_2)^4
       =\Psi(\alpha_2t_2^2)I=\Psi(d_2/b_2)I.
\]
Since \(w^4=T\), this proves self-duality and the central value at \(T\).  The principal scalar units act trivially because \(\gamma_2\) has trace zero, giving the central character.  Each \(\mathcal K_u\) has determinant one and is
self-dual by the rank-two correspondence.  Their tensor product
and its ordinary tensor induction are self-dual.  Their determinant
is trivial on inertia and has Frobenius value \(+1\) in the split
case and \(-1\) in the nonsplit case: the swap on the tensor square
of a two-dimensional space has determinant \(-1\).  The splitting
criterion for \eqref{eq:swan-two-root-polynomial} identifies this
sign with \(\Psi(d_2/b_2)\).  Finally the two pairs in the ratio
\eqref{eq:swan-two-candidate} are self-dual.  Their central epsilon
factors square to one by the functional equation, since \(-1=1\)
in \(F\).  Their ratio is therefore a sign.
\end{proof}

\begin{remark}
The normalization uses the Swan-three minimizing pair. Its conductor identity and local-factor comparison are proved in Corollary~\ref{cor:swan-two-minimizing-pair}.  An unramified sign on the quartic parameter then
multiplies that pair's epsilon factor for \(\psi_F\) by its third
power, equal to the sign itself.  This is the exponent convention in
\eqref{eq:swan-two-candidate}; it does not assert the remaining
comparison.  In general an unramified twist must be raised to the
pair Swan conductor, and cannot be inserted to the first power.
\end{remark}

\begin{lemma}[Scalar factors of the normalized Swan-two types]
\label{lem:swan-two-scalar-gj}
Let \(\pi^0=\pi^0_{b_2,d_2}\) be the representation of
Definition~\ref{def:swan-two-candidate}, and write
\(\omega_{b_2,d_2}=\omega_{\pi^0}\).  Then
\[
 \eps_F(s,\pi^0,\psi_F)
   =\Psi(d_2/b_2)q^{2(1/2-s)}.
\]
For every quasi-character \(\chi\) of positive Swan conductor
\(m\), and every ordinary coefficient \(C\) of \(\chi\) as in
Lemma~\ref{lem:odd-scalar-gj},
\begin{equation}
 \eps_F(s,\pi^0\otimes(\chi\circ\det),\psi_F)
    =\omega_{b_2,d_2}(C)^{-1}
                         \eps_F(s,\chi,\psi_F)^4.
 \label{eq:swan-two-type-scalar}
\end{equation}
In particular the Swan conductors are two in the untwisted case
and \(4m\) in the positive-Swan formula.
\end{lemma}
\begin{proof}
We use the chain and the operators of
Definition~\ref{def:swan-two-candidate} and
Lemma~\ref{lem:swan-two-type-normalization}.  Direct calculation of
the characteristic polynomial of
\(\beta_2=\alpha_2w^{-2}+\varkappa_2w^{-1}\mathsf P_0\) gives
\[
 \det(ZI-\beta_2)=Z^4+(d_2/T)Z+b_2^2/T^2,
 \qquad \tr_F(\gamma_2\beta_2)=0.
\]
The second equality follows also from the zero trace of the shift
by \(-3\) and \(4\alpha_2^2/T=0\).  Put
\(E_2=F[\beta_2]\).  Since
\(\beta_2=\alpha_2w^{-2}h_{(0,t_2,t_2,0)}\), the finite model gives
\[
 \Lambda_2(h_{(0,t_2,t_2,0)})
   =\Psi(d_2/b_2)\mathsf M_{2,t_2}\mathsf U_{2,t_2}
   =\Psi(d_2/b_2)\Lambda_2(w)^2,
 \qquad \Lambda_2(\beta_2)=\Psi(d_2/b_2)I.
\]

For the untwisted Godement--Jacquet equation, use the normalized
type trace coefficient and the function
\(\Phi(1+X)=\psi_F(-\tr_F(\beta_2X))\) on
\(X\in\frP_2^2\), zero elsewhere.  The original integral
is its positive group volume.  The Fourier support is
\(\beta_2(1+\frP_2)\).  The ordinary factors cancel on
\(1+\frP_2^2\).  For the quotient represented by \(h_z\),
the Fourier character cancels the linear factor
\(\Psi(\varkappa_2(z_0+z_1))\) of \(\rho_2(h_z)\).  Define
\[
 \mathsf D_2(z)=
 \Psi\bigl(\alpha_2(z_0z_1+z_2z_3)\bigr)
        \mathsf M_{2,z_1+z_3}\mathsf U_{2,z_0+z_2}.
\]
At fixed \(u=z_0+z_2\) and \(v=z_1+z_3\), summing over
\(z_0,z_1\) gives zero unless \(u=v=0\), and gives \(q^2\)
then.  Thus \(\sum_{z\in k^4}\mathsf D_2(z)=q^2I\); the same
identity holds for their inverses.  The self-dual trace volume is
\(\vol(\frP_2^2)=q^{-6}\), and the determinant
factor is \(|\det\beta_2|^{5/2-s}=q^{2(5/2-s)}\).
After the original group volume cancels, these factors give
\(q^{-6}q^{2(5/2-s)}q^2=q^{2(1/2-s)}\), with the stated sign.

For the scalar twist, \(v_F(C)=-m\).  Put
\(\beta_C=\beta_2+C\).  Since
\(\beta_2/C\in\frP_2^{4m-2}\subset\frP_2^2\),
the ordinary type character and the trace identity give
\[
 \Lambda_2(1+\beta_2/C)=1,
 \qquad \Lambda_2(\beta_C)=\omega_{b_2,d_2}(C)I.
\]
The characteristic polynomial gives the exact norm
\[
 N_{E_2/F}(1+\beta_2/C)
     =1+(d_2/T)C^{-3}+(b_2^2/T^2)C^{-4}.
\]
Its two nonconstant terms have valuations \(3m-1\) and \(4m-2\),
both strictly greater than \(m\).  Hence \(\chi\) kills this norm.

We apply Lemma~\ref{lem:odd-scalar-gj} with original lattice
\(\frP_2^{2m+1}\).  Its dual support is
\(\beta_C(1+\frP_2^{2m})\), where the type acts through its
ordinary character because \(2m\ge2\).  Thus every type value
on this support is scalar, and the calculation applies to the
normalized trace coefficient without a dimension factor.  The
middle quotient is exactly the one evaluated in that lemma:
for odd \(m\) its normalized hyperbolic sum is one, and for even
\(m\) its four diagonal coordinates give the fourth power of the
rank-one middle sum.  The constant trace
\(\tr_F(\beta_C)\) is zero.  Restoring the value of \(\chi(C)\), its rank-one Gauss sum, and the type value
\(\omega_{b_2,d_2}(C)\), gives
\eqref{eq:swan-two-type-scalar}.  Only the Godement--Jacquet functional equation \cite{GJ} is used here; no Weil parameter for \(\pi^0\) enters the proof.
\end{proof}

\subsubsection{The Swan-one parameter and its tensor conductors}

\subsection{Local factors and the arithmetic normalization at Swan two}

\begin{proposition}[Quadratic scalar twists of the normalized Swan-two types]
\label{prop:swan-two-quadratic-scalar}
Let \(F=k((T))\) have characteristic two, and let
\(\pi^0=\pi^0_{b_2,d_2}\) and
\(\Sigma_0=S_{b_2,d_2}\otimes\unr_F(\mathfrak e_{b_2,d_2})\)
be the fixed normalized type and candidate of
Definition~\ref{def:swan-two-candidate}.  For every quasi-character
\(\chi\) with \(\chi^2=1\), every \(s\in\C\), and every
nontrivial additive character \(\psi\) of \(F\),
\[
 L(s,\pi^0\otimes(\chi\circ\det))
   =L(s,\Sigma_0\otimes\chi)=1,
 \qquad
 \eps_F(s,\pi^0\otimes(\chi\circ\det),\psi)
   =\eps_F(s,\Sigma_0\otimes\chi,\psi).
\]
For the fixed logarithmic character \(\psi_F\), their common
central value is \(\Psi(d_2/b_2)\).
\end{proposition}
\begin{proof}
By Lemma~\ref{lem:local-kl-tensor-swan}, the tensor
\(\mathcal K_u\otimes\mathcal K_v\) for distinct nonzero labels has
pure slope \(1/2\) and no inertia invariants. The two roots in
\eqref{eq:swan-two-root-polynomial} are distinct.  This proves
the assertion for \(S_{b_2,d_2}\) in the split case.  In the nonsplit case, base change to the unramified quadratic extension.
The split calculation applies there because inertia and its upper ramification
groups are unchanged.  Consequently \(\Sigma_0\) has rank four,
pure slope \(1/2\), Swan conductor two, and no inertia invariants.

Each determinant-one rank-two factor \(\mathcal K_u\) preserves
its alternating determinant pairing.  The product pairing on the
tensor is symmetric, and the ordinary swap in tensor induction
preserves it.  Thus \(S_{b_2,d_2}\), its unramified sign twist
\(\Sigma_0\), and every \(\Sigma_0\otimes\chi\) under
consideration are orthogonal.  Their determinant is the same
unramified quadratic quasi-character \(\omega_{b_2,d_2}\).
In characteristic two, an orthogonal virtual Weil representation
with determinant one has central epsilon factor one
by Lemma~\ref{lem:loc-orthogonal}.  Applying this statement to
\((\Sigma_0\otimes\chi)-\omega_{b_2,d_2}\) gives
\[
 \eps_F(1/2,\Sigma_0\otimes\chi,\psi_F)
   =\eps_F(1/2,\omega_{b_2,d_2},\psi_F)
   =\omega_{b_2,d_2}(T)=\Psi(d_2/b_2).
\]

On the type side the untwisted value is
Lemma~\ref{lem:swan-two-scalar-gj}.  An unramified quadratic twist
does not change it, since its exponent is the even Swan conductor
two.  Every ramified quadratic quasi-character in characteristic
two has positive odd Swan conductor \(m\), by its reduced
Artin--Schreier representative.  Its central rank-one epsilon
factor has square one by the functional equation.  Therefore
\eqref{eq:swan-two-type-scalar}, together with
\(v_F(C)=-m\), gives
\[
 \eps_F(1/2,\pi^0\otimes(\chi\circ\det),\psi_F)
   =\omega_{b_2,d_2}(T)^m=\Psi(d_2/b_2).
\]
For a ramified \(\chi\), its break \(m\) exceeds \(1/2\), so
\(\Sigma_0\otimes\chi\) has Swan conductor \(4m\); this agrees
with Lemma~\ref{lem:swan-two-scalar-gj}.  The Euler factors are
one, and these conductors give the same dependence on \(s\).
The determinant and central-character equality of
Lemma~\ref{lem:swan-two-type-normalization} gives every additive
character by covariance.
\end{proof}

\begin{proposition}[Tame twists of the initial Swan-two types]
\label{prop:swan-two-tame-scalar}
For the normalized pair \((\pi^0_{b_2,d_2},\Sigma_0)\) of
Proposition~\ref{prop:swan-two-quadratic-scalar}, every tame
quasi-character \(\mu\) satisfies
\[
 \eps_F(1/2,\Sigma_0\otimes\mu,\psi_F)
  =\omega_{b_2,d_2}(T)\mu(b_2^2/T^2)^{-1}
  =\eps_F(1/2,\pi^0_{b_2,d_2}\otimes(\mu\circ\det),\psi_F).
\]
The scalar local factors agree for every spectral parameter
and every nontrivial additive character.
\end{proposition}

\begin{proof}
Take \(Q=\mathcal K_{b_2}\). Over an unramified extension
splitting the two roots, Lemma~\ref{lem:local-kl-tensor-swan}
gives wild irreducibility of \(\Sigma_0\) and
\(\Sw(\Sigma_0\otimes Q^\vee)=3<4\), since their sum is \(b_2\).
Both facts concern unchanged inertia groups. Therefore
Lemma~\ref{lem:tame-tensor-drop} gives
\(D_{\Sigma_0}(\mu)=D_Q(\mu)^2=\mu(b_2^2/T^2)^{-1}\).
The untwisted value is \(\omega_{b_2,d_2}(T)\) by
Proposition~\ref{prop:swan-two-quadratic-scalar}.

On the automorphic side, the Godement--Jacquet calculation in
Lemma~\ref{lem:swan-two-scalar-gj} changes only by the inducing
value \(\mu(\det\beta_2)^{-1}\). The determinants in its
principal-unit sum have tame character one, and
\(\det\beta_2=b_2^2/T^2\). This proves the same central factor.
The Swan conductors are two and both Euler factors are one.
The spectral power and determinant covariance give all remaining
parameters as stated.
\end{proof}

\subsubsection{The minimizing quadratic test}

\begin{proposition}[Quadratic conductors of the initial Swan-two type]
\label{prop:swan-two-quadratic-conductors}
For the data of Definition~\ref{def:swan-two-candidate}, the restriction
$S_{b_2,d_2}|_{I_F}$ is irreducible.  For every $a\in k^\times$,
\[
 \Sw((\pi^0_{b_2,d_2})^\vee\times\tau_a)
 =\Sw(S_{b_2,d_2}^\vee\otimes\mathcal K_a)
 =
 \begin{cases}
 3,&a=b_2,\\
 4,&a\ne b_2.
 \end{cases}
\]
Both pairs have trivial Euler factors, including their dual factors.
\end{proposition}

\begin{proof}
Let $\Theta$ be the endo-class of the quartic type.
Lemma~\ref{lem:swan-two-type-normalization} gives
$\deg\Theta=4$, critical index $-1$, and the ordinary restriction
with coefficient $\gamma_2$ on $U_{\mathfrak A_2}^2$.
Let $\Delta_a$ be the endo-class of $\tau_a$.
Transfer its simple character to the same period-four order,
using $\gamma_a=\sqrt a\,w^{-2}$, so $\gamma_a^2=a/T$.
Both $H^2$ groups are $U_{\mathfrak A_2}^2$, with ordinary
coefficients $\gamma_a$ and $\gamma_2$.

The intrinsic distance $\mathbb A$ is computed on this common
realization as $l/4$, where $l$ is the least integer for which
the restrictions to $H^{l+1}$ intertwine.
Independence of this value from the common realization was
proved in \S\ref{sec:normal}.
For $a=b_2$, the restrictions agree at $l=1$.
The distance is not zero, since the endo-class degrees are
four and two.  Hence
$\mathbb A(\Theta,\Delta_{b_2})=1/4$.

For $a\ne b_2$, suppose $g$ intertwines at $l=1$ and put
$P=\frP_2$, $P'=gPg^{-1}$. Equality of the ordinary characters
on $1+(P^2\cap (P')^2)$ gives
\[
 \gamma_2-g\gamma_ag^{-1}\in P^{-1}+(P')^{-1}
\]
by trace duality. Thus a common matrix $Z$ differs from
$\gamma_2$ by $P^{-1}$ and from $g\gamma_ag^{-1}$ by $(P')^{-1}$.
Squaring in the respective orders gives
\[
 TZ^2\equiv b_2 I\bmod P,\qquad TZ^2\equiv a I\bmod P'.
\]
On the reduction of a full lattice in either chain the radical
acts by strictly triangular matrices. The characteristic polynomial
of $TZ^2$ would therefore reduce both to $(X-b_2)^4$ and to
$(X-a)^4$, a contradiction.
Both restrictions to $U_{\mathfrak A_2}^3$ are trivial, since
$\tr(\frP_2)\subset T\OO_F$.
Thus $\mathbb A(\Theta,\Delta_a)=1/2$ in this case.

The quadratic test is minimal at level \(1/2\). At both
distances the volume formulas of \S\ref{sec:normal} give
\[
 \Sw((\pi^0_{b_2,d_2})^\vee\times\tau_a)
       =4\bigl(1/2+\mathbb A(\Theta,\Delta_a)\bigr),
\]
which is three or four as asserted.  This is a calculation on
the local types, without a rank-four correspondence.

On the Weil side, over an unramified extension splitting the roots,
apply Lemma~\ref{lem:local-kl-tensor-swan} to
\(\upsilon_1,\upsilon_2,a\). Their sum vanishes exactly when
\(a=b_2\). This gives both conductor values and irreducibility
on inertia, which are unchanged by the extension. Self-duality
of each quadratic on inertia allows either dual convention.

We also record the inverse Fourier description needed below.
We use the rank-two identification of
Lemma~\ref{lem:rank-two-kloosterman-parameter}.
Over a residue extension containing $\upsilon_1,\upsilon_2$,
the raw Kloosterman trace is
\[
 -\sum_{x\ne0}\Psi(\upsilon_i/x+yx).
\]
Group the product of these two traces by $t=x+z$.
At $t=0$ the coefficient is $-1$.
At $t\ne0$, putting $r=x/(t+x)$ gives the phase
\[
 \frac{b_2+\upsilon_1/r+\upsilon_2r}{t},
 \qquad r\ne0,1.
\]
Define the raw trace
$\operatorname{Kl}_\Psi(c)=-\sum_{r\ne0}\Psi(r+c/r)$.
The coefficient at $t\ne0$ is consequently
\[
 -\Psi(b_2/t)\operatorname{Kl}_\Psi
               (\upsilon_1\upsilon_2/t^2)-1.
\]
Frobenius change of variable gives
$\operatorname{Kl}_\Psi(c^2)
 =\operatorname{Kl}_\Psi(c/\alpha_{\Psi})$.
Since $\upsilon_1\upsilon_2=\alpha_{\Psi}^2d_2^2$, the
Kloosterman argument becomes $d_2/t$.
The constant contributions, including the value at zero,
form the constant function $-1$ on the whole additive line.
Their Fourier transform vanishes for $y\ne0$.

This calculation identifies the inertia representation
\[
 S_{b_2,d_2}|_{I_F}\simeq
 \mathcal F^{(0,\infty)}
 \bigl(\AS_\Psi(b_2/t)\otimes
                       \mathcal K_{d_2}(1/t)\bigr)|_{I_F}.
\]
Indeed the split excision argument in the proof of
Lemma~\ref{rev-even-tensor-identity} below identifies the
integral complexes up to semisimplification independently of the
conductor calculation. Only an unramified normalization is
suppressed here. The description descends on inertia since the extension
splitting the roots is unramified.

The automorphic Euler factors are one because the two
supercuspidals have unequal ranks.
The Weil pair has no inertia invariants because its
inertia-irreducible ranks are four and two.
Replacing both Weil and automorphic pairs by their contragredients preserves
the conductor calculation and the vanishing of inertia invariants, giving the
dual identities.
\end{proof}

\begin{corollary}[The defining minimizing quadratic comparison]
\label{cor:swan-two-minimizing-pair}
Let
$\Sigma_0=S_{b_2,d_2}\otimes
\unr_F(\mathfrak e_{b_2,d_2})$
be the normalized parameter of
Definition~\ref{def:swan-two-candidate}.
Then
\[
 \eps_F(s,(\pi^0_{b_2,d_2})^\vee\times\tau_{b_2},\psi)
 =
 \eps_F(s,\Sigma_0^\vee\otimes\mathcal K_{b_2},\psi)
\]
for every $s$ and every nontrivial additive character $\psi$.
The Euler factors and dual local factors agree as well.
\end{corollary}

\begin{proof}
Proposition~\ref{prop:swan-two-quadratic-conductors} gives
Swan conductor three on both sides and trivial Euler factors.
The ratio $\mathfrak e_{b_2,d_2}$ in
\eqref{eq:swan-two-candidate} is a sign by
Lemma~\ref{lem:swan-two-type-normalization}.
On $\Sigma_0^\vee$ the unramified twist therefore multiplies
the central epsilon factor by
$\mathfrak e_{b_2,d_2}^{-3}=\mathfrak e_{b_2,d_2}$,
exactly the defining ratio.
The equal Swan exponents give every spectral parameter.
The established determinant and central-character
identity gives every additive character.
Self-duality gives the dual comparison.
\end{proof}

\section{The inverse Fourier transform and quadratic tests at Swan two}\runningguide{Part \thepart\quad\S\thesection\qquad The inverse Fourier transform and quadratic tests at Swan two}
\label{rev-even-reduction}\label{rev-section-A19}\label{rev-even-swan-two}\label{rev-section-A12}

At Swan two the tame extension has degree one, and the inverse lies
at the zero end of the Fourier transform.  We recover the datum
constructed in Section~\ref{rev-initial} and prove its quadratic
local-factor identities.  The finite-field Fourier calculation at the
minimizing test distinguishes the two arithmetic descents and determines
the normalization of the initial parameter.

\subsection{The initial inverse and its intrinsic residues}

\subsubsection{The inverse at the zero end of the Fourier transform}

\begin{lemma}[The inverse at Swan two]
\label{rev-even-initial-inverse}
A four-dimensional representation of irreducible inertia and Swan conductor two has a rank-two Fourier inverse. Up to a tame twist this inverse is an Artin--Schreier character of Swan one times a pure rank-two Kloosterman germ.
\end{lemma}
\begin{proof}
The zero-end inverse local Fourier transform takes rank four and break \(1/2\) to rank two and break one with irreducible inertia. Tame inertia has odd order in its finite image; Clifford theory therefore gives an irreducible restriction to wild inertia. Apply Proposition~\ref{prop:scalar-untwist-integral} directly
to this rank-two inverse at break one. The twist still has
irreducible wild inertia, so its Swan is a positive integer
strictly less than two. Every scalar of Swan one agrees on \(U^1/U^2\) with \(\AS_\Psi(a/b)\) for a unique \(a\in k^\times\), where \(b\) is the dual parameter. Distinct \(a\)'s give a quotient of break one and cannot both lower a rank-two break to \(1/2\). The rank-two classification and Lemma~\ref{lem:rank-two-kloosterman-parameter} identify the resulting Swan-one germ with a pure Kloosterman germ up to tame twist: in a simple supercuspidal type the product of the two nonzero affine-root parameters fixes the normalized germ, a residue character sets the central residue character by squaring, and an unramified character supplies the normalizer value.
\end{proof}

\begin{lemma}[Arithmetic Fourier transform of the rank-two inverse]
\label{rev-even-tensor-identity}
For \(a,c\in k^\times\) let \(S_{\mathrm{wt}}\) be the tensor
formed with the weight-zero Kloosterman sheaf below at the roots
of \eqref{eq:swan-two-root-polynomial} for \((b_2,d_2)=(a,c)\),
using tensor induction with ordinary transposition in the nonsplit
case. For the pure parameter \(\mathcal K_c^{(b)}\) over \(k((b))\)
of Lemma~\ref{lem:rank-two-kloosterman-parameter}, one has
\[
 \unr_F(-q^{-1/2})\otimes\mathcal F_\Psi^{(0,\infty)}
 \bigl(\AS_\Psi(a/b)\otimes\mathcal K_c^{(b)}\bigr)
 \simeq S_{\mathrm{wt}} .
\]
\end{lemma}
\begin{proof}
Write \(\Psi(x)=(-1)^{\Tr_{k/\mathbb F_2}(\kappa x)}\).
Fix \(a,c\in k^\times\) and choose the unordered pair \(A,B\) with
\(A+B=a,\ AB=(\kappa c)^2\). For every finite base field \(k_j\)
use the trace lift of \(\Psi\), and write \(Q=|k_j|\). Define the
weight-zero Kloosterman trace by
\[
 K_j(x)=-Q^{-1/2}\sum_{u\ne0}\Psi_j(u+x/u).
\]
Thus \(K(c/b)\) is the raw first cohomology with the
factor \(q^{-1/2}\), whereas \(\mathcal K_c^{(b)}\) has
factor \(-q^{-1/2}\). The input sign passes through local
Fourier transformation and cancels the output sign in the
statement. We therefore use the positive weight factor
\(q^{-1/2}\) on each raw transform. With the cohomological
shift, the normalized Fourier transform of
\(\AS_\Psi(a/b)K(c/b)\) extended by zero at \(b=0\)
agrees on \(X\ne0\) with \(K(AX)\otimes K(BX)\) if the roots split,
and with ordinary tensor induction of \(K(AX)\) from the quadratic
constant extension otherwise. The Fourier normalization is
\(-Q^{-1/2}\sum_b\Psi_j(bX)\cdot\).

For split roots, expand the product. The terms \(u+v=0\) sum to
\(-1\) before the common \(Q^{-1}\) normalization. For \(u+v=bX\ne0\)
use \(r=u/v\ne0,1\); then
\[
  AX/u+BX/v=(a+Br+A/r)/b.
\]
The omitted \(r=1\) terms sum to \(\sum_{b\ne0}\Psi_j(bX)=-1\),
cancelling the first contribution. The raw remaining \(r\)-sum at
each \(b\) is the raw Kloosterman sum at \(AB/b^2\), which equals the
one at \(c/b\). Indeed \(AB=(\kappa c)^2\), and the bijection
\(v=\kappa z^2\) of \(k_j^\times\) gives
\[
 \Psi_j\bigl(v+AB/(vb^2)\bigr)=\Psi_j\bigl(z+c/(zb)\bigr)
\]
by invariance of the absolute trace under squaring.
This proves the claimed Fourier formula. For a
nonsplit pair over \(k_j\), the ordinary tensor-induced Frobenius
trace is \(K_{2j}(AX)\); this uses the swap operator on the tensor
square. Expand it using the trace from \(k_{2j}\). The locus
\(u+\bar u=0\) yields \(-1\) in the raw sum, and away from it
\(r=u/\bar u\) runs through the norm-one torus except \(1\). The
same correction cancels.

Now \(w=Br/b\) has norm \(AB/b^2\), and
\(w+\bar w=(Br+A/r)/b\). At each nonzero norm \(N\),
\[
 \sum_{w:\,Nw=N}\Psi_j(\Tr w)
   =-\sum_{v\in k_j^\times}\Psi_j(v+N/v).
\]
Indeed for every trace \(t\in k_j\), the numbers of solutions in
the two sums add to two, including at \(t=0\), by the roots of
\(Z^2+tZ+N\). This minus sign cancels the single minus sign in
\(K_{2j}\), proving the normalized formula in every degree.

We verify the corresponding arithmetic isomorphism directly.
Over splitting constants use the two integrals as complexes on
\(X\ne0\) with their common shift \([2]\) and twist \((1)\).
After the displayed change of variables the locus \(u+v=0\)
in the original product and the locus \(r=1\) added to the new
integral both have compact direct image the constant complex
\(R\Gamma_c(\mathbf G_{m,\bar k},\AS_\Psi(t))\) before this common
normalization. The respective substitutions are \(t=aX/u\)
and \(t=bX\). Excision cancels them in the Grothendieck group.
For \(r\ne0\) use first \(v'=Br/b\), then \(v'=\kappa z^2\).
The latter map is radicial and
\(\kappa(v'+AB/(v'b^2))=(\kappa(z+c/(zb)))^2\), giving the
same arithmetic Artin--Schreier sheaf. This proves equality
of the two classes over the splitting field.

Both complexes after normalization are lisse sheaves in degree
zero on this torus. For the Fourier integral the two endpoint
Swans at any \(X\ne0\) are two and two, and \(H_c^0,H_c^2\)
vanish by wildness at zero. Stationary phase gives lissity and
only the local transform at \(b=0\) at dual infinity, since the
input is tame at \(b=\infty\). The inverse germ has irreducible
inertia of rank two and break one, so its transform has
irreducible inertia of rank four. Thus the equality of classes
gives an isomorphism over the splitting field.

For nonsplit roots, the intertwining line over the quadratic
constant extension descends up to an unramified sign by Schur's
lemma. The sum of the Fourier traces over \(X\in k^\times\) is
\[
 q^{-1/2}\sum_{b\ne0}\Psi(a/b)K_1(c/b)
   =-q^{-1}\sum_{v\ne0}\Psi(v)
           \bigl(q\,1_{\{a+c/v=0\}}-1\bigr)
   =-\Psi(c/a)-q^{-1}.
\]
It is nonzero, and the trace calculation over \(k\) gives this
same sum for ordinary tensor induction. The sign is therefore
positive.
\end{proof}

\begin{proposition}[Tame twists and the initial Fourier transform]
\label{rev-even-tame-orbit}
Every quartic Weil representation of Swan two with irreducible inertia belongs to a tame-twist orbit of the split or nonsplit tensors in Definition~\ref{def:swan-two-candidate}.
\end{proposition}
\begin{proof}
Put \(D=\AS(a/b)K(c/b)\),
viewed as a lisse rank-two sheaf on \(\mathbf G_m\), of pure break
one at zero and tame at infinity. For a finite tame Kummer character
\(\mu\) let \(H_\mu=\operatorname{FT}(j_!(D\mu))\), using the
preceding normalization; write \(V_\mu\) for its infinity germ. On
\(X\ne0\) it is lisse of rank four, tame at zero, pure of break one
half at infinity and irreducible on inertia. These assertions are
the slope/rank and stationary phase identities; the generic rank
also follows from the Grothendieck--Ogg--Shafarevich formula (GOS), as the input at \(b=0\) has Swan two
and the Fourier kernel gives Swan two at \(b=\infty\) when \(X\ne0\).
At \(X=0\) its only fibre cohomology is the normalized \(H_c^1\)
of rank two by GOS. \(H_c^2=0\) in both computations since the
input is nontrivial irreducible wild at zero. All these rank
statements hold also for
\(H'_\nu=\operatorname{FT}(j_!((D\nu)^\vee))\); on the nonzero-slope
infinity germ local Fourier duality identifies it geometrically
with \(V_\nu^\vee\) (the inversion sign is trivial in characteristic
two; any normalization Tate factor is unramified).

The global compact Euler characteristic of \(H_\mu\otimes H'_\nu\)
on the affine \(X\)-line is independent of \(\mu,\nu\). Indeed
integrate the product of Fourier kernels in \(X\) first; only the
diagonal \(b_1+b_2=0\) contributes, so the Euler characteristic is
that of \(\End D\otimes\mu\nu^{-1}\) on \(\mathbf G_m\),
with common shifts and Tate factors. GOS makes this independent of
the two tame characters. Subtracting the constant fibre dimension
four at \(X=0\) and using tame monodromy there, GOS gives
\(\Sw(V_\mu\otimes V_\nu^\vee)\) independent of both
characters. For the rank-zero virtual representation
\(B_\mu=V_\mu-V_1\), it follows that
\[
 0=-\Sw(B_\mu\otimes B_\mu^\vee)
   =\int_{0}^\infty
      \langle B_\mu|_{I^v},B_\mu|_{I^v}\rangle\,dv .
\]
The finite inertia image then gives \(B_\mu|_P=0\), since in the
finite quotient small positive ramification groups equal the wild
inertia image. Each \(V_\mu\) is irreducible on \(P\) by Proposition~\ref{prop:tame-split}: its tame orbit has size one and its dimension is four.
Consequently \(\Hom_P(V_1,V_\mu)\) is one-dimensional
and stable under the whole local Weil group. It affords a tame (possibly also unramified) scalar character giving
\(V_\mu\simeq V_1\otimes\Hom_P(V_1,V_\mu)\). These
are isomorphisms of Weil representations. Any additional
unramified input character passes through the arithmetic Fourier
functor.

We apply Lemmas~\ref{rev-even-initial-inverse} and~\ref{rev-even-tensor-identity} to the inverse.
\end{proof}

\subsubsection{The intrinsic residues of the quartic type}

The standard factors, the central characters and the minimizing quadratic factor already have the normalizations of Lemma~\ref{lem:swan-two-scalar-gj} and Corollary~\ref{cor:swan-two-minimizing-pair}. The higher-break comparisons use a depth-adapted Whittaker vector. At equal break, the critical residue of the field character is detected by the tensor of three rank-two Kloosterman germs.

\begin{lemma}[Two intrinsic residues of the quartic type]
\label{rev-even-named-digits}
The quartic coefficient of Definition~\ref{def:swan-two-candidate} has intrinsic residues \(b_2,d_2\), in the order given by the root polynomial~\eqref{eq:swan-two-root-polynomial}.
\end{lemma}
\begin{proof}
Put \(X=T\beta_2\), and write \(D=F[X]\). Lemma~\ref{lem:swan-two-scalar-gj} gives
\[
 \det(WI-X)=W^4+d_2T^2W+b_2^2T^2 .
\]
Cayley--Hamilton gives \((X^2/T-b_2)^2=d_2X\). Since \(v_D(X)=2\), \(X^2/T-b_2\) is a uniformizer and the residue of its square divided by \(X\) is \(d_2\). Formula~\eqref{eq:swan-two-root-polynomial} has the same sum and product of Kloosterman parameters as Lemma~\ref{rev-even-tensor-identity}.
\end{proof}

\subsection{Tame tests and tests above the minimizing break}

\subsubsection{The arithmetic factor and the depth-adapted Whittaker vector}

\begin{lemma}[Arithmetic factors away from the equal-break test]
\label{rev-even-weil-higher}
For a tame quadratic test the tensor factor is the product of the standard factors with the trivial character and with the determinant of the test. For an integral-break test of positive break, or a scalar-minimal ramified test of Swan at least three, it is the corresponding determinant-stability factor.
\end{lemma}
\begin{proof}
Let \(S_F,\pi^0\) be the normalized parameter and type of Definition~\ref{def:swan-two-candidate},
\(K/F\) the unramified quadratic extension, and
\(\tau_\eta\) the regular quadratic test attached to \(\eta\) on
\(K^\times\). Set \(h=\Sw_K\eta\) and
\(\omega_\tau=\det\Ind_{W_K}^{W_F}\eta\).
With the logarithmic character fixed above, the Weil factor is
\[
 \eps_F(z,S_F\otimes\Ind_{W_K}^{W_F}\eta,\psi_F)
 =
 \begin{cases}
  \omega_\tau(b_2^2/T^2)^{-1} q^{4(1/2-z)}, &h=0,\\
  \eps_F(z,\tau_\eta,\psi_F)^4, &h\ge1.
 \end{cases}
\]

Indeed \(S_F\) is the orthogonal parameter of Definition~\ref{def:swan-two-candidate} and has unique
break \(1/2\). Its quadratic determinant has integral Swan at most
\(1/2\), so it is unramified, since \(k^\times\) has odd order.
Its restriction \(S\) to \(W_K\) has determinant one. Ordinary
Weil induction reduces the tensor factor to the scalar twist
\(S\eta\) over \(K\), with induction multiplier \(\lambda_{K/F}^4=1\).
At \(h\ge2\) strict determinant stability gives
\(\eps_K(S\eta)=\eps_K(\eta)^4\).

At \(h=1\), first take \(\eta=\chi_1=\AS(\alpha/T)\).
Over \(K\) the representation \(S\chi_1\) is orthogonal
of determinant one since \(\chi_1^2=1\) and \(\dim S=4\).
Thus \(\eps_K(1/2,S\chi_1)=1\) by
Lemma~\ref{lem:loc-orthogonal}.
Also \(\eps_K(1/2,\chi_1)^4=1\).
For general \(\eta=\chi_1\mu\) of depth one, \(\mu\) is tame,
including its unramified part. Apply
\cite[Theorem~4.9]{DeligneHenniart} to \(\chi_1\) and the
rank-zero differences \(S-4\cdot1,\ \mu-1\).
Since \(1/2+0<1\), this preserves
\(\eps_K(S\eta)/\eps_K(\eta)^4\).
The same argument over \(F\), starting from
Proposition~\ref{prop:swan-two-quadratic-scalar}, gives
\(\eps_F(S_F\chi_1\mu)=\omega_{b_2,d_2}(T)\eps_F(\chi_1\mu)^4\)
at the centre for every Swan-one Artin--Schreier character
\(\chi_1\) over \(F\). This proves the depth-one unitary equality. The
common tensor Swan over \(F\) is \(8h\) for every \(h\ge1\),
and the induction constant in \(\eps_F(\tau_\eta)^4\) is
again one.

For \(h=0\), apply strict determinant stability to the dominant
\(S_F\) and the tame virtual representation
\(\Ind\eta-(1\oplus\omega_\tau)\) of rank zero
and trivial determinant, giving \(\eps_F(S_F)\eps_F(S_F\omega_\tau)\).
Lemma~\ref{lem:swan-two-scalar-gj} and Proposition~\ref{prop:swan-two-tame-scalar} give the displayed answer,
including the uniformizer value. The tensor Swan is four.

On the Weil side \eqref{rev-unr-deep-product} holds at every break \(>1\) by strict
determinant stability since \(S_F\) has break \(1/2\). The remaining
scalar-dominant ramified break \(h=1\) has \(\tau=\tau_0\chi\) with
\(\Sw(\tau_0)=1\). For the Weil calculation alone,
apply the boundary argument of Section~\ref{rev-odd-boundary} to \(S_F\) (break \(1/2\))
and \(\rho_0-(1\oplus\omega_0)\), also of break at most \(1/2\).
Use the central-character projection of
\S\ref{rev-odd-variation} for \(S_F\), whose inertia
irreducibility follows over the splitting constants from
Lemma~\ref{lem:local-kl-tensor-swan}. Every resulting field
\(L\) has last permutation break below \(1/2\), and the inducing
line has break \(\psi_{L/F}(1/2)\). This is integral, so
\(L/F\) cannot be tame since a tame ramification index is odd.
The strict midpoint inequality of \S\ref{rev-odd-boundary} gives
\[
 2\psi_{L/F}(1/2)<\psi_{L/F}(1)
      =\Sw_L(\chi_L\lambda_L).
\]
The restricted virtual test has rank zero, determinant one
and breaks at most \(\psi_{L/F}(1/2)\). Thus strict stability
applies on every such field and induction introduces no
constant. Hence the factor is
\(\eps_F(S_F\chi)\eps_F(S_F\chi\omega_0)\).
Here \(\omega_0\) is tame. The preceding Swan-one calculation
over \(F\) gives the two standard scalar factors
and \(\eps_F(\chi\omega_0)/\eps_F(\chi)=\omega_0(c)^{-1}\)
at the ordinary coefficient \(c=C_\chi\). The square of the
unramified quadratic determinant value of \(S_F\) is one. The squared
Tate and rank-two calculation of Section~\ref{rev-odd-boundary} at \(h=2b=1\) gives
\(\eps_F(\tau_0\chi)^4=\eps_F(\chi)^8\omega_0(c)^{-4}\)
at the unitary centre. This gives \(\eps_F(\tau)^4\) as the
Weil factor also at \(h=1\), with tensor Swan \(8\).

\end{proof}

In the following seed and its calibration we use the generic
character \(\psi^\circ(u)=\psi_F(T\sum_{i=1}^3 u_{i,i+1})\).
Thus the spherical reference has a vector of value one at the
identity, and a diagonal stretch with successive differences
\(h+1\) gives the character with coefficient \(T^{-h}\)
relative to \(\psi_F\).

\begin{lemma}[A Whittaker vector adapted to depth one half]
\label{rev-even-seed}
For the normalized Swan-two source
there is a period \(e\in\{2,4\}\) principal lattice chain of radical
\(P\) and a \(\psi^\circ\)-Whittaker vector \(V\) with \(V(1)=1\),
fixed by \(1+P^{n+1}\), \(n=e/2\). We may take the chain diagonal
in the given ordered Whittaker basis, with weights \(w_i\) defined by
\begin{equation}
        \deg(T^L E_{ij})=eL+w_i-w_j,\qquad
                        w_i-w_{i+1}\le e+n.                         \label{rev-even-seed-grade}
\end{equation}
\end{lemma}
\begin{proof}
Indeed the conductor--depth formula for positive-depth supercuspidals
in local type theory gives normalized level \(2/4\). Equivalently,
for a maximal simple stratum of positive level \(n\), period \(e\),
the ordinary character of its type at \(1+P^j\),
\(j=\lfloor n/2\rfloor+1\), has coefficient \(\beta\) with
\(\beta P^0=P^{-n}\). In the matrix Godement--Jacquet functional
equation the inverse ordinary character on this subgroup, extended
by zero, has Fourier support \(\beta+P^{1-j}\) for \(\psi_F\),
by trace duality. Every such matrix has determinant valuation
\(-4n/e\), since \(\beta^{-1}P^{1-j}=P^{n+1-j}\subset P\).
A type coefficient pairing to one gives a nonzero original integral
on the unit determinant shell. The two spectral shell powers give
logarithmic Swan \(4n/e\). Depth zero gives Swan zero by the
depth-zero type conductor formula. Lemma~\ref{lem:swan-two-scalar-gj} thus forces \(n=e/2\).
The type has a vector fixed by \(1+P^{n+1}\).

Translate that vector so that its Whittaker functional is nonzero,
using irreducibility. Apply Iwasawa decomposition and the residue
Bruhat decomposition relative to the Iwahori stabilizing a full
refinement of the type chain: a translate of that chain is an
upper-unipotent translate of a diagonal chain, with a permutation
of its original jumps. Remove this upper unipotent from the vector;
its Whittaker functional changes by a nonzero scalar. Normalize
the value to one. If \(w_i-w_{i+1}\ge e+n+1\), then every
\(1+tE_{i,i+1}\) with \(t\in T^{-1}\OO_F\) would fix this
vector. Its left \(\psi^\circ\) takes a nontrivial value on that
subgroup, which contradicts normalization. This proves \eqref{rev-even-seed-grade}.
In particular a matrix entry on subdiagonal \(d\) of valuation \(L\)
has grade at least \(eL-d(e+n)\). All these assertions concern the
source, with no identification of its finite inducing label.
\end{proof}

\begin{lemma}[The boundary value of the Whittaker vector]
\label{rev-even-calibration}
Every coefficient on the first subdiagonal which survives at integral test break one has Whittaker value one after division by its scalar unit.
\end{lemma}
\begin{proof}
Put
\(D=\diag(1,T^2,T^4,T^6)\) and \(J=J_4\) in
unscaled powers. For each \(c\in\OO_F^\times\),
\begin{equation}
                         V(I+cT^2 J)=1 .                            \label{rev-even-calibration-eq}
\end{equation}
Take \(x=c^{-1}\), \(C=xI+J\), and a scalar character \(\chi\)
with ordinary coefficient \(T^{-1}x\). We use the same unramified
generic principal-series reference as in Proposition~\ref{rev-unr-deep} with its spherical
Whittaker vector. In the Godement--Jacquet functional equation take
\(\Phi(1+M)=1_{T M_4(\OO_F)}(M)\psi_1(\tr(CM))\).
For each source use the coefficient \(V_i(DgD^{-1})\) on the
two compact sets that occur: averaging its Whittaker functional
over a sufficiently small open subgroup gives a smooth
dual coefficient there. For \({\varkappa}=uL\in K_1^{\rm princ}=1+TM_4\)
use upper-unipotent times lower-triangular Gauss factors in the
same subgroup. The diagonal deviations of \(DLD^{-1}\) have grade
at least \(e\); its subdiagonal \(d\) has grade at least
\(e(2d+1)-d(e+n)=e+dn>n\). Thus it fixes the vector. The upper
value is \(\psi_1(\tr J({\varkappa}-I))\), since the Gauss
cross term has depth two. The scalar determinant character gives
the remaining ordinary term \(\psi_1(x\tr({\varkappa}-I))\).
Both original integrals coincide and are nonzero.

The dual support is \(T^{-1}(C+T M_4)\), entirely invertible.
After the common scalar is removed, each inverse is \(uL C^{-1}\)
with $u$ and $L$ defined in the preceding support decomposition. The physical \(C_D=DCD^{-1}=xI+T^2J\)
belongs to \(x(1+P^n)\) by \eqref{rev-even-seed-grade}. It normalizes \(1+P^{n+1}\),
so the whole dual integrand is that of the spherical reference
times \(V(C_D^{-1})\). Their scalar gamma factors agree exactly by
Lemma~\ref{lem:swan-two-scalar-gj} at Swan one and the unramified twist rule. The reference dual
integral is nonzero by the functional equation. Hence
\(V(C_D^{-1})=1\). Since \((T^2J)^2\in P^{2n}\subset P^{n+1}\)
and the scalar unit acts trivially, this proves \eqref{rev-even-calibration-eq}.
\end{proof}

\subsubsection{Higher-break and tame quadratic periods}

\begin{proposition}[Quadratic tests of positive integral break and higher ramified break]
\label{rev-even-higher-tests}
The prescribed Swan-two pair has matching local factors for every positive integral-break quadratic test and every scalar-minimal ramified quadratic test of Swan at least three.
\end{proposition}
\begin{proof}
Compare with the spherical principal series of
Proposition~\ref{rev-unr-deep} at the same central character,
which is unramified. Both pairs have trivial Euler factors
in both directions. We use the integral argument there with
the following bounds in place of the large-break hypothesis.
For integral break \(h\) start with
Lemma~\ref{rev-even-seed} and stretch both sources by
\(D_h=\diag(1,T^{h+1},T^{2(h+1)},T^{3(h+1)})\).
Use the unit companion \(G=M_X\) and the projected quadratic
vector of Lemma~\ref{lem:quadratic-companion-projector}.
For a scalar-leading test take \(X=x+T^{h-h_0}X_0\) in the
notation of that proof, with \(x\) a unit. Its subdiagonal
in the new power basis is still one, even when the order
is nonmaximal. Use the same nilpotent companion \(J\)
for both sources. For \(h=1\) all lower
Gauss factors on the original and dual supports before the rightmost
polynomial are in \(1+TM_4\), with the weighted grade bounds just
proved. The weighted polynomial is
\[
                        R_D=n_XI+p_X T^2J+T^4J^2.
\]
The last term has grade at least \(2n\ge n+1\); the first
subdiagonal has grade at least \(n\). Thus \(R_D\) normalizes the
fixed subgroup. After unit scalar division it lies in \(1+P^{n+1}\)
if \(p_X\) is a nonunit; otherwise its inverse gives value one by
Lemma~\ref{rev-even-calibration}, equation~\eqref{rev-even-calibration-eq}, and reduction modulo \(P^{n+1}\).
Every upper phase is common and moving any weighted lower factor
through \(R_D\) preserves its trivial action. Thus the projected integrands, the quadratic test, and both measures in Proposition~\ref{rev-unr-deep}
give \eqref{rev-unr-deep-product} for all integral-break-one tests, including scalar-leading
tests. Lemma~\ref{rev-even-weil-higher} gives its Weil factor.

For an integral break \(h\ge2\), use the diagonal with successive exponent differences \(h+1\) and the nilpotent shift \(J\). If the chain has period \(e\) and level \(n=e/2\), a lower factor at subdiagonal distance \(a\ge1\) has weighted grade at least \(a(eh-n)>n\) for a raw integral coefficient. Principal diagonal entries have grade at least \(e>n\). In the endpoint polynomial \(n_XI+p_X T^{h+1}J+T^{2(h+1)}J^2\), division by the unit \(n_X\) therefore leaves an element of the fixed subgroup. To see explicitly why the even middle digit presents no
further condition, put \(\ell=\lceil h/2\rceil\),
\(b=\lfloor h/2\rfloor+1\). Use the upper and ordinary
projection of Lemma~\ref{rev-unr-reference} in the grouped
basis. For either source the raw value on \(\mathsf K_\ell^{(4)}\)
is exactly \eqref{rev-unr-middle} with \(A_i=J\), by the
lower bounds just proved and left genericity. Thus the
projected values at one are one. The original support and
volume are as in \eqref{rev-unr-original}. On the dual
support put \(C=G^4\). The determinant cut gives
\(g={\varkappa} C^{-1}\) modulo \(N_2\), with
\({\varkappa}\in\mathsf K_\ell^{(2)}\).
In the factorization \(U_i p_i y_i R_i^{-1}\) of that lemma,
\(p_i y_i\) lies in \(\mathsf K_\ell^{(4)}\). The rightmost
polynomial acts trivially after removing its common unit
scalar. Thus both terms of \eqref{rev-unr-middle} coincide
pointwise, including the product term when \(2\ell=h\).
The column and both Haar measures are unchanged.

For a ramified test of Swan \(2a-1\ge3\), the projector of Section~\ref{rev-period-calc-7} uses the chain of weights \((0,1,0,1)\), the group \(1+\frP^a\), and the diagonal with exponents \((0,a+1,2a+1,3a+2)\). Conjugation by the grouped upper basis change preserves the auxiliary chain. Every lower coefficient after Gauss elimination has valuation at least one, since \(a\ge2\). The successive diagonal weight differences are at least \(a\). A weighted coefficient at subdiagonal distance \(i\) has grade at least \(e+i(ea-e-n)>n\). Here use the nilpotent reference in scaled powers:
the three subdiagonal entries \(1,T,1\) become
\(T^{a+1},T^{a+1},T^{a+1}\). Thus the upper trace is the
required weighted generic character, and the right endpoint is
\[
            (n_X/T)I+p_XT^aJ+T^{2a+1}J^2 .
\]
Here \(n_X/T\) is a unit and \(p_X\in T\OO_F\). The nonscalar entries have grades at least \(e(a+1)-(e+n)\) and \(e(2a+1)-2(e+n)\), respectively, both strictly larger than \(n\). Thus in the notation of \S\ref{rev-period-calc-7} the
nilpotent polynomial \(\Phi(W)=W^4\) gives the same right
action on both raw vectors. The grouped upper change and
the lower bounds above give the same trace character on
\(1+\frP^a\), since the nilpotent shift in scaled powers
raises the auxiliary chain by one and the product error has
grade \(2a+1\). Its probability projector retains value one.
Now \(B=X^4/T^2\) is a quadratic field unit, and the row and
first-column cuts use only this right law and the quadratic
character-type support. They give the original cell
\(1+\frP_2^a\) and its right translate by \(M_B^{-1}\) on
the dual side modulo \(N_2\). The column has volume
\(q^{a+1-(\lfloor a/2\rfloor+1)-\lceil a/2\rceil}=1\).
The field value at \(B\) is common, and the trace cancels
by \eqref{rev-unr-block-trace}. The two changes back to the
original character have identical central and measure factors.
Thus in both ranges multiplicativity for the reference gives
\eqref{rev-unr-deep-product}. Lemma~\ref{rev-even-weil-higher}
identifies the resulting factor.
\end{proof}

\begin{proposition}[The tame quadratic period]
\label{rev-even-tame-tests}
The normalized Swan-two pair has matching local factors for every regular tame quadratic test.
\end{proposition}
\begin{proof}
There is no
nontrivial unramified selftwist of \(\pi^0\): the standard twisting
exponent is two and that of its minimizing quadratic pair is three.
A maximal simple type with field \(D\) has inducing group
\(D^\times J^0\) with determinant valuations multiples of
\(4/e(D/F)\); the corresponding unramified selftwists would fix
its compact induction. Hence \(D/F\) is totally ramified quartic.
The level of its full chain is two by \eqref{rev-even-seed-grade}.
Choose a simple coefficient \(\beta\), \(X=T\beta\), and a
uniformizer \(v\) of \(D\). Then \(v_D(X)=2\) and
\(c=\overline{X^2/T}\in k^\times\). In fact
\[
                         B_0=X^2/T-c
\]
is a uniformizer of \(D\). If its valuation were greater than one,
in the split chain basis \((1,v,X,vX)\) the element \(\beta\) would
differ by a degree-zero endomorphism from \(\gamma=T^{-1}M_x\),
where \(x^2=cT\), \(M_x\) sends \(1,v\) to \(X,vX\) and sends
\(X,vX\) to \(cT,cTv\). The projection onto the first \(F[x]\)-line
along the second commutes with \(M_x\); its residue on the four
chain grades is \((1,0,1,0)\), outside \(\OO_D+P\).
Its commutator with \(\beta\) would belong to \(P^0\), contradicting
\(k_0(\beta)<0\) for the simple level-two stratum.

For the tame test choose any lift \(H\in\OO_K\) of degree-two
residue, \(A=TH\), \(g_A(Z)=Z^2+pZ+n\), and
\(Y=g_A(X)/T\). Then \(Y=c+V\), where \(V\) is a uniformizer:
\(V=B_0+(p/T)X+n/T\), whose last two terms have depths at least
two and four. Work first in \((1,X,V,XV)\), of physical weights
\((0,2,1,3)\), and use \(E=F[x]\), \(x^2=cT\), acting simultaneously
on the pairs. The repeated approximant \(\gamma=T^{-1}M_x\) has
level two, and \(\beta-\gamma\in P^{-1}\). The projection onto the first \(E\)-line along the second commutes
with \(\gamma\), lies outside \(\OO_D+P\), and has commutator with
\(\beta\) in \(P^{-1}\). Hence \(k_0(\beta)\ge-1\); simplicity
gives equality. Thus \(\gamma\) is a defining approximant at level one.
The simple-character recursion on this one-step defining sequence
has
\[
 H^1=U_D^1(1+P_E^1)(1+P^2),\qquad J^1=1+P,\qquad
               P_E^1=P\cap\End_E(D).
\]
The level-two approximant contributes its ordinary character on
\(1+P^2\), and its field-determinant character on \(1+P_E^1\);
the correction is \(\psi_F(\tr((\beta-\gamma)({\varkappa}-I)))\).
In particular it gives \(\psi_\beta\) on \(1+P^2\).

On \(P/P^2\) the four arrows are \(E_{23},T E_{14},E_{31},E_{42}\).
In the commutator pairing for the leading half-turn \(T\beta\)
the radical consists of the two \(E\)-linear arrows, generated by
\(E_{23}+cT E_{14}\) and \(E_{31}+E_{42}\). Equivalently, these
are the two degree-one endomorphisms commuting with \(M_x\) on
the associated graded. Every degree-one field element lies in this
radical by commutation with \(\beta\), so adjoining \(U_D^1\) adds
no other arrow. In the upper radical the \(E\)-determinant factor
is one; the correction on \(1+t(E_{23}+cT E_{14})\) is \(\Psi(\bar t)\):
in this basis the subdiagonal of multiplication by \(X\) is
\((1,T,1)\) and there are no entries farther below that diagonal.

Declare auxiliary weights \((0,1,0,1)\) as in Section~\ref{rev-period-calc-7} and let
\(H_4=1+P_{\rm aux}\). Then \(1+P^2\subset H_4\subset1+P\), and
its image on \(P/P^2\) is precisely the two upper arrows. The character
\(\alpha({\varkappa})=\psi_F(\tr(\beta({\varkappa}-I)))\) on \(H_4\)
is multiplicative: \(X\) advances the auxiliary chain one step.
Indeed in block form this holds on the \(E\)-pairs for \(M_x\), and
the two exceptional columns of \(X-M_x\) are \(TB_0,T B_0V\), in
\(T\) times the integral lattice. The desired character agrees
with the simple character on \(H^1\cap H_4\) by the preceding
ordinary and radical computations. The finite Heisenberg
representation therefore contains the \(\alpha\)-weight: conjugation
by the complementary lower arrow acts transitively on the extensions
from the radical of this maximal isotropic subgroup. Choose a
unit vector of that weight and its dual. The coefficient on \(J\)
extends to a Whittaker seed on \(N_4J\), by left character
\(\psi_F(T^{-1}n_{12}+n_{23}+T^{-1}n_{34})\), zero elsewhere.
Indeed \(N_4\cap J\subset N_4\cap(1+P)\subset H_4\):
the determinant forces a field unit, whose common residue must
be one, and its remaining two possible degree-one arrows are upper.
The ordinary trace on that subgroup equals the stated generic character.
The seed has value one and is globally right \(\alpha\)-equivariant.
This is a Whittaker vector by compact induction.

Pass to the grouped basis \((1,X,Y,XY)\) by the upper block shear
\(I+c(E_{13}+E_{24})\). It preserves the auxiliary chain, normalizes
the upper unipotent and its generic character, preserves vanishing
of the lower-left block, and transports the ordinary coefficient by
conjugation. On the mirabolic, an element of the Whittaker
support can use only a principal field factor: if its nonzero
fixed last row is \(L\), then
\(L(M_{e^{-1}}-I)=L({\varkappa}-I)\) with \({\varkappa}\in1+P\), after conjugation
by \(M_e\) if necessary. If \(v_D(e^{-1}-1)\le0\), applying this
identity to each field ideal contradicts the strict decrease of
the image ideal at least once in four steps. An element fixing
the first vector likewise forces \(e^{-1}\in1+\pp_D\),
by evaluation on \(1\). The field factor in either case is absorbed
in \(1+P\). If in addition the lower-left block vanishes, then
in any expression \(n{\varkappa}\), \({\varkappa}\in1+P\), its lower-left block vanishes
as well, since the lower diagonal block of \(n\) is invertible.
The two lower physical arrows \(E_{31},E_{42}\) are therefore
absent, so \({\varkappa}\) is in \(H_4\). Conversely \(N_4 H_4\) has the stated ordinary value everywhere, and conjugation by the displayed upper shear preserves these support and character conditions.

These are precisely the hypotheses needed for the source in
Section~\ref{rev-period-calc-4}. The original \(\diag(g,I)\) forces
\(g\in N_2H_2\), \(H_2=1+P_2\); on this group the source has
the stated ordinary trace. The Section~\ref{rev-period-calc-4} lower-block translations force
the dual column into \(T\OO^2\), of self-dual volume one.
At zero column put \(B=T^{-2}\Phi_X(A)\), \(\Phi_X\) the quartic
multiplication polynomial. The constant-term valuation is two
and all other terms after evaluation at \(TH\) have valuation
at least three. Hence \(B\) is a unit with scalar residue.
The polynomial relations \eqref{rev-unr-polynomial} hold, \(Y\) is a unit in
\(k^\times U_D^1\), and it acts by a scalar in the Heisenberg type. The matrix \(P_0(g)M_Y\) fixes the first
basis vector and has zero lower-left block. The preceding support
lemma and \eqref{rev-unr-block-trace} give exactly \(g\in N_2H_2M_B^{-1}\) in the dual,
with the same ordinary trace as in Section~\ref{rev-period-calc-4}. Both quotient integrals
therefore see the quadratic vector only on the indicated domains.

Compare the tame quadratic test with the generic principal
series \(1\boxplus\omega_\tau\), first with unitary parameters.
We use the \emph{same} artificially chosen integral \(H\) and basis for
both tests. Both have normalized \(\psi_F^{-1}\)-Whittaker vectors
fixed by \(1+TM_2(\OO_F)\). For the tame supercuspidal use
its finite cuspidal Whittaker vector. For the principal series use
a finite-level induced section supported on the open Bruhat cell
modulo \(T\); on \(wn(t)\), \(t\in\OO_F\), take the opposite
Jacquet-integrand character, so the Jacquet integral at one is
nonzero. Outside this unit ball the section vanishes, and the
section is fixed by the principal congruence group because both
inducing characters are tame. Normalize its value to one.
Transport each by \(Q=\diag(1,T)\).

On \(N_2H_2\)
the upper Gauss factor is the prescribed left character, and the
remaining factor after transport is in \(1+TM_2\). On
\(N_2H_2 M_B^{-1}\) the additional transported multiplication
matrix is a unit scalar modulo \(T\) and therefore contributes
just the common central value. Thus the original and dual
integrands for these two tests coincide, including the scalar action of \(Y\), which is shared because the source is
identical. Their original integral is the positive Section~\ref{rev-period-calc-4} volume.
The determinant transports are identical. Rank-one multiplicativity
now gives the source factor
\(\eps(\pi^0)\eps(\pi^0\omega_\tau)\), exactly the
Weil expression in Lemma~\ref{rev-even-weil-higher}, with its spectral and uniformizer factors.
Unramified variation restores arbitrary spectral parameters.
\end{proof}

\subsection{The minimizing test and its arithmetic normalization}

\subsubsection{The field-unit value and its tame variation}

\begin{lemma}[The first field-unit value]
\label{rev-even-native-digit}
On the first nonzero field-unit quotient the scalar of the type is the additive character determined by its second intrinsic residue.
\end{lemma}
\begin{proof}
For the totally
ramified simple type just constructed let
\(B_0=X^2/T-c\), and put \(\lambda=\overline{B_0^2/X}\in k^\times\).
Its scalar action on \(1+tB_0\), for \(t\in k\), equals \(\Psi(\lambda t)\).
The ordinary restriction on \(U_D^2\) is trivial, since \(\beta\pp_D^2\)
is integral and the residue of every field trace there is a multiple
of four in characteristic two. Work in \((1,X,B_0,XB_0)\) and retain
the purely inseparable approximant \(x^2=cT\). Modulo \(P^2\),
multiplication by \(B_0\) is the \(E\)-linear map
\[
                  L=E_{31}+E_{42}+\lambda(E_{23}+cT E_{14}).
\]
Indeed \(B_0^2\equiv\lambda X\bmod\pp_D^3\) and
\(X^2=T(c+B_0)\). The field-determinant character for the repeated
approximant is trivial on \(1+\pp_E\): evaluate it on
\(\diag_E(1+z,1)\in1+P^2\), where the ordinary
\(\gamma\)-trace vanishes by pure inseparability. Since
\(1+tM_{B_0}=(1+tL)(1+t(1+tL)^{-1}(M_{B_0}-L))\), the defining
recursion gives its phase as
\[
 \psi_F\big(\tr((\beta-\gamma)tL)
                   +\tr(\beta t(M_{B_0}-L))\big)
   =\psi_F(t\Tr_{D/F}(\beta B_0)).
\]
The discarded product has strictly positive grade; also
\(\tr_F(\gamma L)=0\) by \(E\)-linearity.
Finally \(T=X^2/(c+B_0)\) gives \(dT/T=dB_0/(c+B_0)\).
In particular \(D/F\) is separable and trace--residue gives
\(\Res_D\beta B_0\,dT/T
 =\Res_D(B_0/X)dB_0=\lambda\).
This proves the claimed whole first-digit character.

For a pure Swan-one quadratic test with \(Z^2=zT\), \(z\ne c\),
replace \(Y\) in the preceding automorphic proof by
\(g_Z(X)/T=c+z+B_0\); it is a unit. The same ordinary group, two
vanishing lower-left blocks and Section~\ref{rev-period-calc-7}'s quadratic opposite
character give the equal-volume quotient with field factors
\(\Lambda(Y)^{-1}\vartheta_\tau(\Phi_X(Z)/T^2)^{-1}\).
The second argument is a unit with residue \((c+z)^2\).
The pure quadratic field is purely inseparable, so its ordinary
character on principal units is trivial; its pure residue label
is trivial as well. The remaining source unit action is
\(\Psi(\lambda/(c+z))\). The central-power transport of Section~\ref{rev-period-calc-7}
therefore gives
\[
     \eps(s,\pi^0\times\tau_z,\psi_F)
          =\omega_{\pi^0}(T)\Psi(\lambda/(c+z))\,
                   q^{4(1/2-s)} .
\]
Here the central square from the pure quadratic test is one.
In the tame principal-series calculation with two trivial inducing
characters the corresponding source endpoint is
\(\omega_{\pi^0}(T)\Psi(\lambda/c)\).
Its standard scalar factors multiply to one at the centre, hence
\(\omega_{\pi^0}(T)=\Psi(\lambda/c)\).
The mismatch has Swan four, while the defining minimizing pure
test has Swan three. This identifies \(c=b_2\) (trivially also
if \(k=\mathbb F_2\)). Lemma~\ref{rev-even-named-digits} gives the second residue of the prescribed type.
\end{proof}

\begin{proposition}[Tame variation at the minimizing test]
\label{rev-even-minimizing-tame}
The normalized automorphic factors at the equal-break tests and their tame translates are determined by the two field residues and the single minimizing sign.
\end{proposition}
\begin{proof}
Let \(Z^2=zT\) be
the pure Swan-one test generator. Put
\(Y=g_Z(X)/T=B_0+c+z\) and \(B_\tau=\Phi_X(Z)/T^2\).
For any tame scalar character \(\mu\), including its unramified
factor, the analytic quotient at the unitary centre is
\[
 \frac{\eps(\pi^0\times(\tau_z\otimes\mu),\psi_F)}
      {\eps(\pi^0\times\tau_z,\psi_F)}
  =\begin{cases}
    \mu((c+z)^4/T^4)^{-1},&z\ne c,\\
    \mu(c\lambda^2/T^3)^{-1},&z=c.
   \end{cases}
\]
It holds for all spectral parameters since the Swan is unchanged.

We use the auxiliary group and the source type of Lemma~\ref{rev-even-native-digit}. At
\(z=c\) the element \(Y=B_0\) is a uniformizer. Choose the source
vector \(v\) of upper weight \(\alpha\) and its unitary dual weight
functional \(L\), normalized by \(L(v)=1\).
For any inducing vector \(v'\) let \(W_{v'}\) use this \emph{same} left
functional on \(N_4J\). On \(N_4H_4\) it has the exact value
\(W_{v'}(n{\varkappa})=\psi(n)\alpha({\varkappa})L(v')\). This uses the left weight
of \(L\), whether or not \(v'\) has right weight \(\alpha\).

The original support and first dual column cut use \(W_v\)
with its original right eigenlaw and are unchanged. At zero column
write
\[
       W_v(P_0(g))=W_{\Lambda(Y)^{-1}v}(P_0(g)M_Y).
\]
The second support argument fixes the first vector and has zero lower-left
block, so the two support arguments above put it in \(N_4H_4\)
wherever it contributes. Formula \eqref{rev-unr-polynomial} remains valid. In particular
\(U=P_0(M_{B_\tau}^{-1})M_Y\) is upper of weighted generic
value one and preserves the auxiliary chain because the coefficient bounds are those proved in Section~\ref{rev-period-calc-4}. The matrix \(M_{B_\tau}\) is invertible over
\(F\); at \(z=c\) it has lattice translation one on the quadratic
chain. Indeed the common resultant gives
\(N_{E_\tau/F}B_\tau=N_{D/F}Y\), of valuation one.
It therefore normalizes \(H_2\).
From
\(P_0(g)M_Y=\diag(I,gM_{B_\tau})U\)
the zero-column quotient is supported on
\(N_2 H_2 M_{B_\tau}^{-1}\). There it has the same upper and
ordinary characters for both tests by \eqref{rev-unr-block-trace}, multiplied by the
single overlap \(L(\Lambda(Y)^{-1}v)\). The overlap is nonzero:
otherwise the complete pure minimizing dual integral would vanish,
contrary to the functional equation and its nonzero original
integral. No scalar action of the uniformizer on \(v\) is used.

The tame twist has identical original integrand since on
\(N_2H_2\) the determinant is principal.
In the transported dual quotient it contributes exactly
\(\mu(N_{E_\tau/F}B_\tau)^{-1}\), since the other determinant
factors are principal. Restoring the central basis powers of Section~\ref{rev-period-calc-7}
replaces \(B_\tau\) by \(T^{-2}B_\tau=f_\beta(\beta_\tau)\),
so the ratio is \(\mu(T^{-4}N_{D/F}Y)^{-1}\).
The common overlap, all original field values and both Haar factors
cancel. When \(z\ne c\) the norm reduces to \((c+z)^4\).
When \(z=c\), the identity \(T=X^2/(c+B_0)\) implies
\(T\equiv B_0^4/(c\lambda^2)\bmod\pp_D^5\), hence
\(\overline{N_{D/F}(B_0)/T}=c\lambda^2\); equivalently take the
constant coefficient of its Eisenstein polynomial or its four
conjugate leading terms. This proves the asserted physical variation,
including the unramified exponent three at the matched residue.

The pure quadratic presentations used here are those of
Lemma~\ref{lem:quadratic-swan-one-tame-orbits}.
\end{proof}

\begin{lemma}[The Swan-two compact types up to tame twist]
\label{rev-even-compact-orbits}
Two maximal Swan-two quartic types with $t(\pi)=1$ and the same intrinsic residues give tame twists of one another. Up to a tame twist each such type occurs in Definition~\ref{def:swan-two-candidate}.
\end{lemma}
\begin{proof}
Consider the quartic maximal simple types of level two on the full period-four chain, with totally ramified quartic parameter field \(D\). Every Swan-two supercuspidal with $t(\pi)=1$ has such a type by Proposition~\ref{prop:quartic-automorphic-self-twists} and the conductor formula in Lemma~\ref{lem:quartic-analytic-swan-depth}, since period four gives level equal to the Swan conductor. Write \(X=T\beta\), \(c=\overline{X^2/T}\), \(B_0=X^2/T-c\), and \(\lambda=\overline{B_0^2/X}\). Both \(c,\lambda\) lie in \(k^\times\), since \(B_0\) is a uniformizer by the critical-index argument in Proposition~\ref{rev-even-tame-tests}. The pair determines the representation up to a tame scalar twist, including unramified twists.

We use the basis \((1,X,B_0,XB_0)\) of physical weights \((0,2,1,3)\). The radical \(P\) and its powers then depend only on these weights. For the purely inseparable approximant \(x^2=cT\), use \(M_x\) on both pairs and \(\gamma=M_x/T\). On \(1+P^2\) the ordinary character depends only on \(c\), because \(\beta-\gamma\in P^{-1}\) and \(\tr_F P\subset T\OO_F\). The radical in \(P/P^2\) is generated by
\[
 R_+=E_{23}+cT E_{14},\qquad R_-=E_{31}+E_{42}.
\]
Both representatives are \(E=F[x]\)-linear, square-zero, and have unipotent \(E\)-determinant one. Thus the defining recursion gives \(\Psi(t)\) on \(1+tR_+\), and \(\Psi(\lambda t)\) on \(1+tR_-\) for \(t\in k\). For the lower evaluation, \(\tr(\gamma R_-)=0\), and \(\tr(\beta R_-)\bmod T\) is the \(X\)-coordinate of \(B_0^2\bmod\pp_D^3\), namely \(\lambda\). Indeed the fourth column of \(M_X\) is \(T(cB_0+B_0^2)\) and its third column is \(XB_0\). The upper evaluation uses the lower subdiagonal \((1,T,1)\). By the recursion in Proposition~\ref{rev-even-tame-tests}, \(H^1/(1+P^2)\) is exactly these two radical lines and \(J^1=1+P\). The specified restrictions determine the entire character on \(H^1\), including products of the two radical lifts. The finite Heisenberg representation on \(J^1\) is uniquely determined by that character.

In the associated graded order \(M_{B_0}\) has degree-one term
\[
                         R_-+\lambda R_+ .
\]
This follows by multiplication on the four basis vectors, using \(B_0^2\equiv\lambda X\bmod\pp_D^3\) and \(X^2=T(c+B_0)\). In the common matrix coordinates two parameters with the same \(c,\lambda\) therefore have uniformizer matrices differing additively by \(P^2\), and hence multiplicatively by \(1+P\). As \(D/F\) is totally ramified, their full inducing groups are the same group
\[
               J=\langle M_{B_0}\rangle\, k^\times(1+P).
\]
The two extended types on \(J\) restrict to the same irreducible Heisenberg representation on \(J^1\). After identifying these restrictions, Schur's lemma makes their quotient a character of \(J/J^1=\mathbb Z\times k^\times\). Such a character is the restriction of a tame character composed with \(\det_F\): on the central \(k^\times\) the determinant is the fourth power map, a bijection, and \(v_F(\det M_{B_0})=1\) permits arbitrary prescription of the remaining unramified value. Compact induction gives the claimed tame twist.

Lemma~\ref{rev-even-named-digits} supplies a representative for each of the two nonzero residues.
\end{proof}

\subsubsection{The triple Kloosterman tensor}

Put \(X=T^{-1}\), \(\Psi(x)=(-1)^{\Tr_{k/\mathbb F_2}(\kappa x)}\),
and the weight-zero Kloosterman sheaf
\[
 K_j(t)=-Q^{-1/2}\sum_{v\in k_j^\times}\Psi_j(v+t/v),\qquad Q=q^j .
\]
Let \(A,B\) be distinct nonzero conjugate or rational residues with
\(A+B=a,\ AB=(\kappa d)^2\), \(a,d\in k^\times\), and put
\({\sigma_{\rm sp}}=\Psi(d/a)\). This is \(+1\) in the split case and \(-1\)
in the nonsplit case. Let \(S\) be the tensor of \(K(AX),K(BX)\) in
the split case and ordinary tensor induction in the nonsplit case.
The group action in tensor induction uses the flip of the two
factors. Put \(R=S\otimes K(CX)\), \(C\in k^\times\), \(D=a+C\).

\begin{proposition}[The tensor of three Kloosterman germs]
\label{rev-even-triple-kloosterman}
The tensor \(R\) has Swan conductor four when \(D\ne0\) and
three when \(D=0\). For every tame quasi-character \(\eta\), its
local factor at the logarithmic additive character is
\begin{equation}
 \eps(z,R\eta,\psi_F)=
 \begin{cases}
 {\sigma_{\rm sp}}\,\Psi(d/D)\,
   \eta(D^4/T^4)^{-1}q^{4(1/2-z)}, &D\ne0,\\
 -{\sigma_{\rm sp}}\,\eta(Cd^2/T^3)^{-1}q^{3(1/2-z)}, &D=0 .
 \end{cases}                                                     \label{rev-even-kloosterman-eq-1}
\end{equation}
\end{proposition}
\begin{proof}

The rank-two trace normalization matters: multiplying the pure test
by \(\unr(u)\) multiplies these answers by \(u^4\)
and \(u^3\), respectively. An extra unramified source normalization
has the same power.

The representation \(S\) is irreducible on inertia by the
normalized Fourier tensor identity for
\(\AS_\Psi(a/b)K(d/b)\) and the slope transformation.
Thus \(R\) has no infinity inertia invariants by the different
ranks four and two. The same is true for every tame twist: \(S\)
is irreducible even on wild inertia (its tame orbit size divides
four and is odd). The global tensor on \(\mathbf G_m\) consequently
has neither \(H_c^0\) nor \(H_c^2\). At zero its Weil--Deligne
representation is
\[
                    \Sp_4\oplus\Sp_2
                         \oplus{\sigma_{\rm sp}}\Sp_2 ,
\]
where \({\sigma_{\rm sp}}\) denotes the unramified sign. Indeed the proof of Lemma~\ref{lem:rank-two-kloosterman-parameter}
gives a single block \(\Sp_2\) for normalized \(K\), with
invariant Frobenius \(q^{-1/2}\). In the nonsplit case
over the quadratic constants this block is the restriction
of the same normalized block over \(k\). To see this, the
two eigenvalues of the returning Frobenius are \(q^{-1},q\),
and its monodromy maps the second eigenspace isomorphically
onto the first. These data determine the block up to isomorphism.
For a restricted block, tensor induction is its tensor square
with the extra flip on the nontrivial coset, by identifying
the two copies using the ground action. Thus the first pair
has blocks \(\Sp_3\) and \({\sigma_{\rm sp}}\Sp_1\), since
the alternating line alone has negative flip. Tensoring with
the third block gives the displayed decomposition.

First take \(\eta=1\). Let \({\sigma_{{\rm sp},j}}={\sigma_{\rm sp}}^j\). Expansion at all
\(X\in k_j^\times\) in the three Fourier variables, followed by
the sum over \(X\), gives the inner factor
\[
         Q\,1_{\{A/u+B/v+C/w=0\}}-1 .
\]
In the nonsplit case \(v=\bar u\) and \(u\) is in the quadratic
constant extension. The trace normalization for the whole sum is
\(-{\sigma_{{\rm sp},j}}Q^{-3/2}\); in that case the two conjugate variables
constitute one degree-two Kloosterman trace. Quotienting by common
scalars gives the smooth projective conic
\(Avw+Buw+Cuv=0\), with the coordinate vertices removed. It has
\(Q-(1+{\sigma_{{\rm sp},j}})\) remaining points. Its section by \(u+v+w=0\)
has one point at \(D=0\), or \(1+({\sigma_{\rm sp}}\Psi(d/D))^j\) when
\(D\ne0\). Indeed the quadratic on \(x=u/v\) is
\(Bx^2+Dx+A=0\). For \(D\ne0\), \(Bx/D\) satisfies
\(Y^2+Y=AB/D^2\), and the nonsplit descent \(x\mapsto1/\bar x\)
adds the interchange of the two roots. The equality of the
absolute trace of \(AB/D^2\) with that of \(\kappa d/D\) follows
by Frobenius.

For each projective point the sum over its scalar
is \(Q-1\) on the section and \(-1\) off it. The unconstrained
sum over all three variables is \(-{\sigma_{{\rm sp},j}}\). Consequently the
Frobenius eigenvalues of \(H_c^1\) are
\[
                q^{-3/2},\quad q^{-1/2},\quad{\sigma_{\rm sp}} q^{-1/2},
       \qquad \Psi(d/D)\sqrt q\ \text{if }D\ne0 .
\]
These trace identities hold over all finite extensions, hence
also give the dimensions and determinants. The invariant fibre at zero injects into \(H_c^1\)
by excision, since a global section of the extension by
invariants would be fixed at infinity, where there are no
invariants. The block calculation above gives the first three
eigenvalues on this subspace, with multiplicities. Thus the central root of the middle
cohomology is \(-\Psi(d/D)\) when \(D\ne0\) and \(+1\) otherwise.
Put \(n=\dim H_c^1\) on the torus. By GOS this is the Swan
at infinity. For \(dX/X\) the zero-extension factor at zero
is \(q^{-8}\) by \eqref{eq:loc-rules} on the eight unramified
graded lines. The invariant stalk has signed determinant
\(-\sigma_{\rm sp} q^{-5/2}\). At infinity the zero-extension
factor is \(q^{(n-8)/2}\eps(1/2,R,\psi_F)\). Thus for the
extension by invariants the right side of \eqref{eq:loc-line}
is
\[
 -\sigma_{\rm sp}q^{(n-3)/2}\eps(1/2,R,\psi_F).
\]
The left side is \(-\Psi(d/D)\sqrt q\) for \(D\ne0\) and one
for \(D=0\). This gives \eqref{rev-even-kloosterman-eq-1}
for the trivial character.

For the tame calculation take first a nontrivial residue character
\(\mu\), trivially extended to the uniformizer. The global
Kummer trace \(\mu(X)\) has local unit character \(\mu\) at infinity
and \(\mu^{-1}\) at zero. Set \(g_j(\mu)=Q^{-1/2}
\sum_{v\ne0}\mu_j(v)\Psi_j(v)\). Summing first over \(X\), then over
the simultaneous scalar in \((u,v,w)\), gives the exact trace
\begin{equation}
 \sum_{X\in k_j^\times}\mu_j(X)\Tr R(X)
  =-{\sigma_{{\rm sp},j}} Q^{-1/2} g_j(\mu)^2
       \sum_{\substack{[u:v:w]\in\mathcal T(k_j)\\ f\ne0}}\mu_j(f)^{-1}.
                                                                    \label{rev-even-kloosterman-eq-2}
\end{equation}
Here \(f=(u+v+w)(A/u+B/v+C/w)\) and \(\mathcal T\) is the projective torus with the described
split/nonsplit descent. The use of simultaneous scalars is valid
also on the descended torus by Hilbert 90. The Gauss square is
the trace of a single constant line with Frobenius \(g_1(\mu)^2\),
by lifting of finite-field Gauss sums.

Compactify the fibres \(f=z_{\rm pen}\) as plane cubics
\[
        (u+v+w)(Avw+Buw+Cuv)=z_{\rm pen} uvw.
\]
Their six missing points are the three vertices and the three
axis points on \(u+v+w=0\). They form constant permutation
sheaves as \(z_{\rm pen}\) varies. Away from \(0,D,\infty\) the
cubics are smooth of genus one: the torus critical condition
is \(u^2:v^2:w^2=A:B:C\), of critical value \(D\) when this lies
in the open torus of nonzero \(f\); directly each of the six
boundary points is smooth for \(z_{\rm pen}\ne0,\infty\).

Write \(E^0\) for normalized elliptic \(R^1\) on this open.
There is a virtual extension \(\mathcal E\) on \(\mathbf G_m\),
equal to \(E^0\) where smooth, obtained from the fibre
complex by subtracting the constant degree-zero, degree-two
and boundary permutation terms and applying their common
normalization. This uses only additivity in the Grothendieck
group; at \(D\) retain its entire virtual fibre. The constant
terms have zero global cohomology after any nontrivial Kummer
twist. For clarity put
\[
 H_\mu=H_c^1(\mathbf G_{m,\bar k,X},R\otimes\mu),\qquad
 J_\mu=R\Gamma_c(\mathbf G_{m,\bar k,z_{\rm pen}},
                        \mathcal E\otimes\mu^{-1}).
\]
Here \(\mu\) on either torus denotes the Kummer sheaf with that
trace. In the Grothendieck group of Frobenius modules,
\[
 [H_\mu]=-[\unr(\sigma_{\rm sp}g_1(\mu)^2)]\,[J_\mu].
\]
Indeed the sum on the left of \eqref{rev-even-kloosterman-eq-2}
is \(-\Tr(\Fr^j\mid H_\mu)\). The sum over the projective torus
on the right is \(-Q^{1/2}\Tr(\Fr^j\mid J_\mu)\), since the
elliptic term is in degree one and the subtracted constant
terms vanish after twisting. This uses the full virtual fibre
at \(D\) when \(D\ne0\). The identities for all \(j\) determine
the virtual class by the power sums of the nonzero eigenvalues.
In particular \(-\chi(J_\mu)=n=\dim H_\mu\), equal to \(4\)
or \(3\) by GOS, and
\[
 \det(-\Fr\mid H_\mu)
   =\bigl(\sigma_{\rm sp}g_1(\mu)^2\bigr)^n
                     \det(-\Fr\mid J_\mu)^{-1}.
\]
The sign \(\sigma_{\rm sp}^n\) cancels in ratios, including for
ordinary tensor induction over a nonsplit pair.

The endpoint types follow by a direct description of the elliptic
curve. It suffices to calculate after a quadratic unramified
extension to split \(A,B\); the inertia statements and tame
variation descend. Put \(v=1,u=x,\ h=z_{\rm pen}+D,\ P=Bx^2+hx+A\).
Then
\[
 (A+Bx)w^2+P w+C x(x+1)=0.
\]
In Artin--Schreier coordinates the right side is
\(Cx/P+C(C+z_{\rm pen})x^2/P^2\); subtracting an
Artin--Schreier coboundary gives \(\sqrt{Cz_{\rm pen}}\,x/P\) over
the perfection. For the two roots \(r_i\) of \(P\), set
\(t=(x+r_1)/(x+r_2)\). The phase is \(p/t+u_0+{p_+}t\), with
\[
       u_0=\sqrt{Cz_{\rm pen}}/h,\qquad p{p_+}=ABCz_{\rm pen}/h^4 .
\]
Using the absolute-trace character \(\Psi_1\), this identifies
\(E^0\) with \(K_1(ABCz_{\rm pen}/h^4)\) multiplied by
\(\AS_1(u_0+\sqrt{AB}/h)\).
Indeed on the cover ordering the roots the substitution
\(s=p_+t\) gives the Kloosterman equation
\(y^2+y=s+a/s\), \(a=pp_+\), after the constant translation
of Artin--Schreier class \(u_0\). The changes extend on the
smooth projective models and identify their first cohomology.
Exchanging the roots induces \(s\mapsto a/s\). Its quotient
has function field \(k(y)\) over the geometric coefficient
field, hence genus zero. The invariant part of first cohomology
is therefore zero, so descent multiplies by the sign of the
root ordering. The quadratic equation gives this cover class
\(AB/h^2\), equivalent to \(\sqrt{AB}/h\) over the perfection.
A constant sign from splitting \(A,B\) cancels in ratios. In
particular at infinity one has unramified-sign \(\Sp_2\)
(the Kloosterman argument has a triple zero).

For \(D\ne0\) the
same holds at zero (a simple zero). For \(D=0\) the zero germ is
\begin{equation}
       K_1(ABC/z_{\rm pen}^3)\otimes
                 \AS_1((C+\sqrt{AB})/z_{\rm pen}) ,
                                                                    \label{rev-even-kloosterman-eq-3}
\end{equation}
up to an unramified twist. Here the underlying local representation
is irreducible on inertia: the cubic pullback preserves the
irreducible two-dimensional wild inertia action of \(K_1\).
Thus any discrepancy between arithmetic descents from a quadratic
constant extension is indeed unramified (or one can compare local
tame variations directly using their identical geometric inertia).
At the semistable endpoints the same assertion follows from the
single special block.

When \(D\ne0\), compare the preceding normalized determinants for
two nontrivial characters \(\mu,\nu\) by Lemma~\ref{lem:loc-line} with the actual stalk at \(D\) on
the \(z_{\rm pen}\)-line. The local-zero and local-infinity factors
of \(E^0\mu^{-1}\) use reciprocal tame characters.
Their product, including the global \(q^2\) in \eqref{eq:loc-line},
is \(g(\mu)^2g(\mu^{-1})^2=1\). The unramified factors have
exponent zero for a nontrivial tame character at a logarithmic
differential. At \(D\) the Kummer character is unramified with
value \(\mu(D)^{-1}\). Writing \(J=\mathcal E_D\), its exponent
from the extension by inertia invariants of \(E^0\), followed by
the punctual correction, is
\[
 (2+\Sw_D E^0-\dim(E^0)^I)
       -(\chi(J)-\dim(E^0)^I)
       =2+\Sw_D E^0-\chi(J)=4 .
\]
The last equality is GOS and the already known global virtual
dimension \(n=4\); it holds even if the singular cubic is
reducible. On the \(X\)-line both stalks are zero.
The tame factor at zero is \(q^{-4}g_1(\mu)^8\), since each
of the eight graded lines has zero logarithmic unramified
exponent after twisting. Thus
\[
 \det(-\Fr\mid H_\mu)
   =q^{n/2}g_1(\mu)^8\eps(1/2,R\mu,\psi_F)
\]
for either value of \(n\). When \(n=4\) the Gauss power cancels
exactly the one in the expression through \(J_\mu\). The infinity-factor
quotient at \(\mu,\nu\) is therefore \((\mu/\nu)(D)^{-4}\).

When \(D=0\), the only pencil endpoints are \(0,\infty\). Write
\(\xi\) for a tame local unit character at \(z_{\rm pen}=0\).
In \eqref{rev-even-kloosterman-eq-3} the AS term of Swan at most one leaves the tame
epsilon variation unchanged by the two-perturbation
Deligne--Henniart formula \cite{DeligneHenniart}, since \(1+0<3/2\). For the remaining
Kloosterman term that variation equals \(\xi(ABC/\kappa^2)^{-1}\).
Indeed put \(w=z_{\rm pen}^3\), so that \(dw/w=dz_{\rm pen}/z_{\rm pen}\).
Induction over this tame cubic reduces it to twisting
\(K_1(ABC/w)\) by the tame virtual representation
\(\Ind\xi-\Ind1\).
The determinant quotient is \(\xi\) on the embedded base
multiplicative group by transfer. Tame determinant stability
for the wild rank-two \(K_1(ABC/w)\) gives the claim: its
ordinary tame residue is \(ABC/\kappa^2\) at \(\Psi_\kappa\).
This last rank-two formula also follows by summing a single
Kloosterman trace against a multiplicative character, giving
two equal finite Gauss factors for \(\Psi_1\), and dividing
by the two local tame Gauss factors at \(\Psi_\kappa\) at the
opposite endpoint. The finite Gauss-sum factorization remains valid when \(\xi\) has order divisible by three. In the pencil, \(\mu^{-1}(z_{\rm pen})\) has
local unit character \(\mu\) at zero. Its other endpoint has
local character \(\mu^{-1}\) and contributes \(g(\mu)^2\).
Together with \(g(\mu)^6\) from \eqref{rev-even-kloosterman-eq-2} this again cancels the
original local-zero factor \(g(\mu)^8\). The quotient of
the infinity factors at \(\mu,\nu\) is
\((\mu/\nu)(ABC/\kappa^2)^{-1}\).

Finally the tame variation of any wild representation having
no wild-trivial constituent is a character of the tame twist,
by determinant stability, applied slopewise. Thus comparison
at any nontrivial \(\mu\) and \(\mu^2\), also nontrivial since
\(k^\times\) has odd order, fixes the quotient to the untwisted
factor when \(q>2\). For \(q=2\) the group of residue
characters is trivial. The unramified component contributes its
uniformizer value to the power \(4\) or \(3\) by the logarithmic twist rule.
Since \(ABC/\kappa^2=Cd^2\), this completes \eqref{rev-even-kloosterman-eq-1}.
\end{proof}

\begin{lemma}[The arithmetic normalization of the minimizing tensor]
\label{rev-even-named-kl-sign}
For the Swan-two type with residues \(b_2,d_2\in k^\times\)
of Definition~\ref{def:swan-two-candidate}, the unramified
twist in \eqref{eq:swan-two-candidate} has uniformizer value
\(\mathfrak e_{b_2,d_2}=\Psi(d_2/b_2)\). The unitary root number of the uncorrected Weil pair
\(S_{b_2,d_2}^{\vee}\otimes\mathcal K_{b_2}\) at the logarithmic character is \(+1\).
\end{lemma}
\begin{proof}
Let \(K(uX)\) denote the weight-zero sheaf in Proposition~\ref{rev-even-triple-kloosterman}, whose trace is minus the normalized Kloosterman sum. Write \(\nu=\unr_F(-1)\). The compactly supported first cohomology of the Kloosterman kernel has trace minus the unnormalized sum. Lemma~\ref{lem:rank-two-kloosterman-parameter} therefore gives \(\mathcal K_u=\nu\otimes K(uX)\), and the identical assertion over the quadratic constant field uses its own unramified sign. Write \({\sigma_{\rm sp}}=+1\) for split roots and \(-1\) for nonsplit roots, and let \(S_{\mathrm{wt}}\) denote the weight-zero tensor. Then
\[
              S_{b_2,d_2}=\unr_F({\sigma_{\rm sp}})\otimes S_{\mathrm{wt}}.
\]
In the split case the two negatives multiply to \(+1\). In the nonsplit case Frobenius exchanges the tensor factors and its square on the chosen rank-two factor is the Frobenius over the quadratic constant field. Tensor induction of its unramified sign therefore has value \(-1\) on the original Frobenius. All the signs are self-dual.

At test residue \(C\), the named pair differs from the weight-zero triple by \(\unr_F(-{\sigma_{\rm sp}})\). It multiplies the central value by \((-{\sigma_{\rm sp}})^4=1\) when \(C\ne b_2\). At \(C=b_2\), Proposition~\ref{rev-even-triple-kloosterman} gives the weight-zero central root \(-{\sigma_{\rm sp}}\), and
\[
                  (-{\sigma_{\rm sp}})^3(-{\sigma_{\rm sp}})=1 .
\]
For \(q=2\) the only residues are \(b_2=d_2=C=1\). The roots of \(Z^2+Z+1\) lie in \(\mathbb F_4\); both the tensor-induction sign and the pure-test sign are \(-1\), and their product is already \(+1\). Formula~\eqref{eq:swan-two-candidate} thus has denominator one.

The numerator is computed from the field element of Proposition~\ref{rev-even-minimizing-tame}. Set \(\alpha=\alpha_2\), \(v=\varkappa_2\), \(t=v/\alpha\), and \(B=X^2/T-b_2\). Index the chain vectors of Definition~\ref{def:swan-two-candidate} from \(0\) to \(3\). Squaring its defining operator gives
\[
    B=\alpha v\,w\bigl(1+t\,w\diag(0,0,1,0)\bigr),
    \qquad \Lambda_2(B)=\mathsf M_{2,t}\mathsf H_2\mathsf U_{2,t}
                       =\mathsf H_2 .
\]
Indeed \(\mathsf P_0+w^2\mathsf P_0w^{-2}=1\) and
\((w\mathsf P_0 w^{-1})\mathsf P_0=\diag(0,0,1,0)\).
The field basis \((1,X,B,XB)\) on \(e_0\) is
\((e_0,\alpha e_2,\alpha v e_1,\alpha^2v e_3+\alpha v^2T e_0)\).
Its grade-one upper arrows therefore have \(z_0=z_2=0\); the change in the last vector is itself an upper arrow and preserves this isotropic subgroup. On it the required ordinary character is \(\Psi(vz_1)\), by the trace against \(\beta_2\). The operator is
\(\Psi(vz_1)\mathsf M_{2,z_1+z_3}\). Its normalized weight line is spanned by the unit point mass at \(0\). Its matrix coefficient at \(\Lambda_2(B)^{-1}\) is \(+q^{-1/2}\).

In the matched integral of Proposition~\ref{rev-even-minimizing-tame}, the upper element at the endpoint has generic value one, and the pure test character on its field is trivial. Haar volumes and absolute-value powers are positive at the centre. The remaining phase from the change of basis is \(\omega_{\pi^0}(T)=\Psi(d_2/b_2)={\sigma_{\rm sp}}\), by Lemma~\ref{lem:swan-two-type-normalization}. The functional equation gives modulus one. Hence
\[
                   \mathfrak e_{b_2,d_2}=\Psi(d_2/b_2).
\]
Thus \(S_{b_2,d_2}\otimes\unr_F(\mathfrak e_{b_2,d_2})
=S_{\mathrm{wt}}\) in both cases, as in
Lemma~\ref{rev-even-tensor-identity}. In particular
\(\mathfrak e_{1,1}=-1\) when \(q=2\). Its third power gives
the same sign at the minimizing test.
\end{proof}

\subsubsection{Scalar factors after arithmetic normalization}

\begin{proposition}[The Swan-two arithmetic constant]
\label{prop:swan-two-arithmetic-constant}
Let \(F=k((T))\) have characteristic two and take the base member
\(\Sigma_2=S_{b_2,d_2}\otimes
\unr_F(\mathfrak e_{b_2,d_2})\) of Definition~\ref{def:swan-two-candidate}
with trivial tame twist.  For $u\in k^\times$,
let $\mathcal K_u$ be the normalized rank-two Swan-one Fourier
parameter, and put
\[
 Y_u=\Sigma_2^\vee\otimes\mathcal K_u,\qquad
 \nu_c=\AS_{\Psi,F}(c/T)\quad(c\in k^\times).
\]
With $\Delta(V)=\eps(1/2,V,\psi_F)$ for the fixed additive character,
one has
\[
                     \Delta(Y_u\otimes\nu_c)=1
                     \qquad(u,c\in k^\times).
\]
\end{proposition}
\begin{proof}
There is a direct local proof. In the last case of
Lemma~\ref{rev-even-weil-higher}, take the minimal test
\(\mathcal K_u\), of break \(1/2\) and determinant one, and
the dominant scalar \(\nu_c\), of break one. The strict midpoint
inequality on the inducing fields there gives
\[
 \Delta(Y_u\otimes\nu_c)=\Delta(\Sigma_2^\vee\otimes\nu_c)^2=1.
\]
The last equality uses self-duality and \(-1=1\) in \(F\).
This argument uses only the Weil calculation and works also
at the minimizing residue.

We give the independent determinant calculation as well.
Put $y=T^{-1}$.  It uses the following auxiliary sheaves and rank-two local Fourier identities.  For a nonzero residue
label $v$, let $\mathcal K_v^{\mathrm{raw}}$ be the rank-two lisse
Weil sheaf on the $y$-torus whose geometric fiber at $y$ is
\[
 H^1_{\mathrm c}\!\left(\mathbb G_{m,\bar k,z},
          \AS_\Psi(v/z+yz)\right).
\]
Over the defining field of $v$, the character $\Psi$ is extended by
trace.  Let $\{\upsilon_1,\upsilon_2\}$ be the unordered
Frobenius-stable pair of nonzero Kloosterman parameters for $\Sigma_2^\vee$.
By Definition~\ref{def:swan-two-candidate}, $Y_u$ is the infinity germ
of the normalized triple tensor
\[
 \mathcal H_{\mathrm n}
 =\bigl(\mathcal K_{\upsilon_1}^{\mathrm{raw}}
       \otimes\mathcal K_{\upsilon_2}^{\mathrm{raw}}
       \otimes\mathcal K_u^{\mathrm{raw}}\bigr)
       \otimes\mathcal U(c_{\mathrm{FT}}),
 \qquad c_{\mathrm{FT}}=\pm q^{-3/2}.
\]
Here $\mathcal U(c_{\mathrm{FT}})$ is the constant Weil line on the \(y\)-torus
with Frobenius eigenvalue \(c_{\mathrm{FT}}\).
Only its eighth power enters this determinant calculation.
Lemma~\ref{rev-even-named-kl-sign} gives
\(c_{\mathrm{FT}}=-q^{-3/2}\) for this base member.  If the first two labels are conjugate,
their product is descended by ordinary tensor induction, so Frobenius
interchanges those two factors.  This identifies
$\mathcal H_{\mathrm n}$ as a rank-eight lisse Weil sheaf over $k$;
the identification of its infinity germ uses the normalized rank-two Swan-one Kloosterman parameter of Lemma~\ref{lem:rank-two-kloosterman-parameter}.

Each unnormalized rank-two sheaf has tame unipotent zero germ with arithmetic
graded lines $1$ and $\overline{\mathbb Q}_{\ell_0}(-1)$, and
slope $1/2$ at infinity.  Rank-one break integrality makes its
determinant tame at infinity.  Since the determinant is geometrically
trivial at zero, it is the constant line whose Frobenius value is the
cardinality of its defining field.  Thus the
unnormalized triple determinant at zero has Frobenius value $q^{12}$.  In the
nonsplit case the determinant sign from interchanging the two
rank-two factors occurs twice after tensoring with the third factor,
so the same value holds.  Since
$c_{\mathrm{FT}}^8q^{12}=1$, the determinant of $\mathcal H_{\mathrm n}$ is the constant Weil
line of Frobenius one.  In particular, $\det Y_u=1$, and the same
normalization holds on its tame zero germ.

Let $\operatorname{pr}_y$ and $\operatorname{pr}_c$ be the two
projections from $\mathbb G_{m,y}\times\mathbb G_{m,c}$ over $k$.
On the punctured $c$-line define
\[
 \mathcal B=R^1\operatorname{pr}_{c,!}
 \bigl(\operatorname{pr}_y^*\mathcal H_{\mathrm n}
                   \otimes\AS_\Psi(cy)\bigr).
\]
Its geometric fibers are
\[
 \mathcal B_c=H^1_{\mathrm c}\!\left(
       \mathbb G_{m,\bar k,y},
       \mathcal H_{\mathrm n}(y)\otimes\AS_\Psi(cy)\right).
\]
Each rank-two Fourier factor has slope $1/2$, so all slopes of $Y_u$
are at most $1/2$.  Therefore its twist
by $\nu_c$, for $c\ne0$, is pure of slope one and has Swan conductor
eight.  The zero germ remains tame; compact cohomology in degrees
zero and two vanishes.  The Euler characteristic formula gives rank
eight, and stationary phase gives a lisse Weil sheaf $\mathcal B$
on this punctured line.

At $c=\infty$, stationary phase gives only the local
$(0,\infty)$ transform of the tame zero germ.  This transform is
exact, takes the trivial line to itself, and commutes with constant
twists.  The preceding arithmetic determinant calculation therefore
shows that $\det\mathcal B$ is unramified there with Frobenius one.

It remains to prove tameness at $c=0$.  Enlarge the residue field to contain all the labels. For \(v\ne0\)
let \(\ell_v\) be the character by which \(I_F^{1/2}\) acts on
\(\mathcal K_v\), and set \(\ell_0=1\). The last ramification group
centralizes the wild image; wild irreducibility makes the action
scalar. Its values have order at most two. For distinct nonzero
\(v,w\), take \(b_2=v+w,\ d_2=\sqrt{vw}/\alpha_{\Psi}\) in
Proposition~\ref{prop:swan-two-quadratic-conductors}. Its split
case gives Swan conductor three for
\(\mathcal K_v\otimes\mathcal K_w\otimes\mathcal K_{v+w}\).
All its breaks are at most \(1/2\). A nontrivial scalar action
on \(I_F^{1/2}\) would give Swan conductor \(8/2=4\).
Consequently \(\ell_v\ell_w=\ell_{v+w}\). The assertion for
\(v=w\) follows from \(\ell_v^2=1\), and unramified extension
preserves the upper ramification groups. Put
$A=\upsilon_1+\upsilon_2+u\in k$.

If $A\ne0$, write
$Y_u=\bigoplus_iY_i$ on geometric inertia, with $Y_i$ irreducible
of rank $2d_i$ and $\sum_i d_i=4$.  The rank-two Fourier parameter
$\mathcal K_A$ has the same last scalar action as every $Y_i$;
its inverse local Fourier transform on inertia is
$\xi_A=\AS_\Psi(A/x)$.  The inverse local Fourier transform $U_i$ of
$Y_i$ is irreducible, with rank and Swan conductor
$d_i$. To compare Hom conductors, apply the Euler characteristic
argument of Proposition~\ref{rev-even-tame-orbit} to
\(U_i^\vee\) and \(\xi_A\). Both have break one. We can first
extend constants to stabilize the inertial constituents and
use \cite[Theorem~2.2.2.2]{Laumon} to realize the two inputs
at zero on \(\mathbb G_m\), tame at infinity.
The transforms of their zero extensions have infinity germs
\(Y_i^\vee,\mathcal K_A\) on inertia, by local Fourier duality
in characteristic two. At zero they are tame with stalk ranks
\(d_i,1\), the two Swans by GOS. On the punctured line
they are lisse. Thus the Euler characteristic of the product
on the affine line is \(d_i-\Sw\Hom(Y_i,\mathcal K_A)\).
Integrating first in the dual coordinate leaves the diagonal
with a Tate twist, giving \(-\Sw(U_i^\vee\xi_A)\). Hence
\[
 \Sw(U_i^\vee\xi_A)
   =\Sw\Hom(Y_i,\mathcal K_A)-d_i<d_i.
\]
Indeed, cancellation of the common last scalar makes every slope of
the rank-$4d_i$ Hom space strictly smaller than $1/2$.  Thus
$U_i^\vee\xi_A$ has slope below one.  The upper group at one acts
on each $U_i$ through $\xi_A$, so its action on the determinant of
the direct sum $\bigoplus_i U_i$ is
$\xi_A^{\sum_i d_i}=\xi_A^4=1$.  There is no higher break;
integrality of a rank-one break makes this determinant tame.
If $A=0$, all slopes of $Y_u$ are strictly below $1/2$ and all
slopes of its inverse local Fourier transform are below one, so the same rank-one
integrality argument applies.

The Fourier nearby-cycle sequence at $c=0$ has constant stalk
$H^1_{\mathrm c}(\mathbb G_{m,\bar k},\mathcal H_{\mathrm n})$
and quotient given by the inverse local Fourier transform of $Y_u$.
The compact
second cohomology vanishes because the wild restrictions of
$\Sigma_2$ and $\mathcal K_u$ are irreducible of different
ranks.  Hence $\det\mathcal B$ is tame at zero.  It is tame at
both ends and locally trivial at infinity, so the geometric tame
fundamental group of $\mathbb G_m$ makes it geometrically constant.
Its Frobenius value at infinity is one.  Thus
$\det\mathcal B$ is the constant Weil line of Frobenius one,
including its arithmetic action.

Finally the normalized two-end identity is
\[
 \det\!\left(\Fr_k\mid H^1_{\mathrm c}\right)
   =(-1)^{s_V-8}q^{(s_V-8)/2}\Delta(V),
 \qquad s_V=\Sw(V).
\]
We have already proved $\det Y_u=1$, and
$\det(Y_u\otimes\nu_c)=1$ because $\nu_c^2=1$ and $\dim Y_u=8$;
thus the change from $d(1/T)$ to the fixed differential $dT/T$
introduces no determinant factor.  Taking $V=Y_u\otimes\nu_c$
gives \(s_V=8\). The left side is the Frobenius
value of \(\det\mathcal B\) at \(c\), hence one. This proves
the stated arithmetic constant.
\end{proof}

\begin{corollary}[Scalar factors of the initial Swan-two types]
\label{cor:swan-two-high-scalar}
For the fixed pair \((\pi^0,\Sigma_0)\) of
Proposition~\ref{prop:swan-two-quadratic-scalar}, let \(\mu\)
be a tame quasi-character and let \(\chi\) be any quasi-character
of arbitrary Swan conductor.  The scalar local factors of
\(\pi^0\otimes((\mu\chi)\circ\det)\) and
\(\Sigma_0\otimes\mu\chi\) agree for every spectral parameter
and nontrivial additive character.
\end{corollary}
\begin{proof}
Put \(\nu=\mu\chi\) and \(m=\Sw(\nu)\).
For \(m=0\), apply Proposition~\ref{prop:swan-two-tame-scalar}.
Suppose now that \(m\ge2\).  The largest break
of \(\Sigma_0\) is \(1/2<m/2\).
The strict stability formula
\cite[Theorem~4.6 and Lemma~4.7]{DeligneHenniart}, applied to
\(\Sigma_0-4\) against \(\nu\), gives
\[
 \eps_F(1/2,\Sigma_0\otimes\nu,\psi_F)
   =\det\Sigma_0(C)^{-1}\eps_F(1/2,\nu,\psi_F)^4,
\]
where \(C\) is its ordinary coefficient in the fixed
character convention.  This equals the type formula
\eqref{eq:swan-two-type-scalar}.

For \(m=1\), write \(\nu=\chi_1\mu_1\), where
\(\chi_1=\AS_{\Psi,F}(a/T)\), \(a\in k^\times\), and
\(\mu_1\) is tame.  This is possible because
\(U_F^1/U_F^2\) has exponent two.  We apply the mixed-twist theorem
\cite[Theorem~4.9]{DeligneHenniart} with ramified representation
\(\chi_1\) and the two virtual representations of dimension zero
\(\Sigma_0-4\cdot1\) and \(\mu_1-1\).
Their largest breaks are \(1/2\) and zero, whereas
\(\chi_1\) has break one; thus the required strict inequality is
\((1-1/2)+(1-0)>1\).  Multiplicativity of epsilon factors gives
\[
 \frac{\eps_F(1/2,\Sigma_0\otimes\chi_1\mu_1,\psi_F)}
      {\eps_F(1/2,\Sigma_0\otimes\chi_1,\psi_F)}
 =\left(
   \frac{\eps_F(1/2,\chi_1\mu_1,\psi_F)}
        {\eps_F(1/2,\chi_1,\psi_F)}\right)^4.
\]
Proposition~\ref{prop:swan-two-quadratic-scalar} evaluates the
denominator on the left as \(\omega_{b_2,d_2}(T)\), and the
quadratic functional equation makes the fourth power of the
denominator on the right equal to one.  Since \(v_F(C)=-1\), this is \eqref{eq:swan-two-type-scalar}.
An arbitrary unramified part of \(\mu_1\) is retained: its
exponents on the two sides are respectively four and four
times one.  In both cases the conductors are \(4m\), the Euler
factors are one, and determinant covariance supplies the stated
spectral and additive-character generality.
\end{proof}

\subsubsection{Completion of the Swan-two correspondence}

\begin{theorem}[Correspondence at Swan two]
\label{rev-even-swan-two-comparison}
The map defined in Definition~\ref{def:swan-two-candidate} gives a bijection on the quartic scalar-twist orbits of irreducible inertia
and minimal Swan conductor two. For each corresponding pair it gives
the determinant, $L$-factor and epsilon-factor identities
\eqref{eq:matching-relation} for every character and every generic
quadratic test, including the dual identities.
\end{theorem}
\begin{proof}

\noindent\proofstep{1}{The two residues and the unramified value}\hypertarget{proofstep:2380324}{}  Lemma~\ref{rev-even-compact-orbits} and Proposition~\ref{rev-even-tame-orbit} give coverage. The unique residue giving tensor Swan three is \(b_2\). At the minimizing test, Lemma~\ref{rev-even-named-kl-sign} computes the arithmetic sign in the convention of~\eqref{eq:swan-two-candidate}. A tame twist \(\nu\), trivial at \(T\), changes the factor by \(\nu(b_2d_2^2)^{-1}\), by Propositions~\ref{rev-even-minimizing-tame} and~\ref{rev-even-triple-kloosterman}. These characters separate \(k^\times\), and squaring is bijective there. Thus the two residues agree on both sides. The standard and minimizing twisting exponents are two and three, so their values fix the remaining unramified normalization. Equivalently the prescribed ratio~\eqref{eq:swan-two-candidate} is a sign and its third power equals itself. 

\noindent\proofstep{2}{The quadratic tests}\hypertarget{proofstep:2381201}{}  The unramified quadratic tests are tame
(Proposition~\ref{rev-even-tame-tests}) or of positive integral
break (Proposition~\ref{rev-even-higher-tests}). In the ramified
family Proposition~\ref{rev-even-higher-tests} treats both minimal Swan at least
three and every scalar-dominant twist, of integral break. The
remaining tests have minimal Swan one, with arbitrary tame and
unramified parts. For \(z\ne b_2\), the proof of
Lemma~\ref{rev-even-native-digit} and Proposition~\ref{rev-even-triple-kloosterman}
give the same central value
\(\Psi(d_2/b_2)\Psi(d_2/(b_2+z))\), since the unramified sign
enters to the fourth power. For \(z=b_2\) use
Lemma~\ref{rev-even-named-kl-sign}. The two tame variation formulas
in Propositions~\ref{rev-even-minimizing-tame}
and~\ref{rev-even-triple-kloosterman} then give all the translates.

\noindent\proofstep{3}{Passage to scalar orbits}\hypertarget{proofstep:2381837}{}  Corollary~\ref{cor:swan-two-high-scalar}
gives every character twist, and Lemma~\ref{rev-all-normalizations}
gives the dual identities and the non-supercuspidal tests. Distinct extended-type realizations with these same factors are identified by local converse after transfer of a scalar twist. The determinant and scalar and quadratic test identities extend to the scalar orbits by the twist identities on the two sides.
\end{proof}

\chapter{Irreducible inertia at higher even minimal Swan conductor}\label{part:higher-even}

Let the minimum Swan conductor be $2m$ with $m>1$ odd.
Tame induction now reduces the Fourier transform to a rank-two
representation over an extension of degree $m-2$. We recover the
quartic type from this representation and determine its extension
to the multiplicative group of the type field. The final comparison
also gives the inverse (Theorem~\ref{rev-even-higher-comparison}).

\section{The quartic type at higher even Swan conductor}\runningguide{Part \thepart\quad\S\thesection\qquad The quartic type at higher even Swan conductor}
\label{rev-even-higher}\label{rev-section-A20}

Fix a scalar-minimal quartic Weil parameter \(\Sigma\) with irreducible inertia and even Swan \(2m>4\). The odd integer \(m\) is half its Swan conductor. Proposition~\ref{prop:even-fourier-inverse} supplies a tame extension of degree \(m-2\) on the dual trait and a rank-two representation there. The quartic coefficient comes from the stationarity equation for its determinant twist. The field-unit character and the value on a uniformizer must be determined, and Proposition~\ref{rev-even-recover-input} must recover the original rank-two input.

\subsection{The stationary field and the extended simple character}

\subsubsection{The stationary coefficient and its character}

We use Lemma~\ref{lem:quartic-common-restriction} for the
quadratic approximation. It remains to identify its exponent
for the field furnished by the stationary equation.

\begin{proposition}[The stationary field and its critical exponent]
\label{rev-even-quartic-field}
The stationary equation for a minimizing decomposition of the rank-two input defines a simple, totally ramified quartic stratum. Its critical exponent is the negative of the minimal Swan conductor of that input.
\end{proposition}
\begin{proof}
Take \(s=2m\equiv2\pmod4,\ s>4,\ d=m-2\). In the degree-\(d\)
tame stabilizer field \(E=k((u))\) on the dual side choose
\(b=b_0u^{-d}\), where \(b\) is the infinity coordinate.
Write the rank-two input as \(\chi\tau_0\), where \(\chi\) has
Swan \(m\), \(\tau_0\) has odd minimum \(r<2m\), and take its
rank-two local type field \(L/E\), original coefficient \(\gamma\),
and extended character \(\xi_0\). Thus \(L/E\) is totally
ramified of degree two, \(v_L(\gamma)=-r\), and
\(\xi_0(1+x)=\psi_E\Tr_{L/E}(\gamma x)\) for
\(v_L(x)\ge(r+1)/2\). This includes an inseparable type field.
In these coordinates \(\psi_E\) uses \(du/u=db/b\).
Take an ordinary coefficient \(C\in E\) for \(\chi\) on
\(U_E^{(m+1)/2}\), of valuation \(-m\). Put
\[
 \beta=C+\gamma,\quad T=b/\beta,\quad T_0=b/C,\quad
 F=k((T)),\quad F_0=k((T_0)),\quad \Delta=2m-r .
\]
Then \(v_LT=v_LT_0=4,\ v_L(\beta)=-2m,\ \Delta>0\) is odd, and
\(T/T_0\in1+\pp_L^\Delta\), with nonzero leading change.
This realizes \(L/F\) as a totally ramified degree-four field.

Set \(l=(m-1)/2\), \(X=bT^l\), \(x_0=bT_0^l\). The latter
is a uniformizer of \(E\) over \(F_0\). In its Eisenstein
polynomial \(f_{T_0}\) substitute \(T\) for \(T_0\).
In \(f_T(X)-f_{T_0}(x_0)\) the square changes at order at
least \(4+2\Delta\), the linear term at order at least
\(6+\Delta\), and the constant term at exactly \(4+\Delta\)
by its nonzero first digit. Hence \(v_L(f_T(X)/T)=\Delta\).
This odd value gives four distinct basis weights for
\(1,X,f_T(X)/T,Xf_T(X)/T\), so \(F[\beta]=L\), and proves
maximality. By Lemma~\ref{lem:quartic-common-restriction},
\begin{equation*}
 k_0(\beta,\mathfrak A)=\Delta-2m=-r. 
\end{equation*}
Thus the stratum \([\mathfrak A,2m,0,\beta]\) is simple.
Write \(\frP\) for the radical of \(\mathfrak A\).

Choose a uniformizer \(w\) of \(L\). The basis
\(e=(1,w,u,wu)\) has weights \(0,1,2,3\) over both fields.
The additive isometry \(\Phi(\sum a_i(T_0)e_i)=\sum a_i(T)e_i\)
and its inverse differ from the identity by maps raising
valuation by at least \(\Delta\), since \(T/T_0\in U_L^\Delta\).
\end{proof}

\begin{lemma}[Corestriction of the stationary coefficient]
\label{rev-even-derived-coefficient}
The leading derived coefficient is the ordinary coefficient of the lower type, with the logarithmic differentials on both traits.
\end{lemma}
\begin{proof}
In the \(F_0\) realization, \(C\) generates the totally ramified
quadratic field \(E/F_0\) and is \(F_0\)-minimal because \(m\)
is odd. Its transport \(\beta_0=\Phi M_C\Phi^{-1}\) is a simple
quadratic approximation. Write \(M_b\) for \(F_0\)-linear
multiplication in the basis \(e\), and \(D_0=T_0\partial_{T_0}\)
for entrywise coefficient differentiation. If \(h=T/T_0-1\),
Laurent expansion in that basis gives
\[
 \Phi(y)=y+hD_0y+O(\pp_L^{v_Ly+2\Delta}).
\]
Here \(h=\gamma/C+O(\pp_L^{2\Delta})\) in characteristic
two. Multiplication by \(h\) commutes with \(M_b\) and belongs
to the \(E\)-centralizer. Conjugating \(b/T\) by \(\Phi\) yields
\[
 \Phi^{-1}M_\beta\Phi-M_C
   =M_{\gamma/C}T_0^{-1}D_0(M_b)
        \pmod{\frP_0^{-r+\Delta}} ,
\]
where \(\frP_0\) uses the \(F_0\)-structure. In particular
\(\beta-\beta_0\in\frP^{-r}\).

We use the corestriction \(s:\End_{F_0}L\to
B=\End_E L\) adjoint to the trace residue pairings
at \(dT_0/T_0\) and \(du/u\). It is \(B\)-bimodular and carries
\(\frP_0^j\) into \(\frP_B^j\) by the lattice
dualities \((\frP^j)^*=\frP^{1-j}\) for the two
logarithmic characters. On the two copies of \(E\),
\[
                          s(D_0(M_b))=u\,db/du=b .
\]
In fact, over any totally ramified \(k((v))/k((t))\),
\begin{equation}\label{eq:matrix-residue-totally-ramified}
 \Res_t\tr(M_z\,dM_b)
       =\Res_v z\,db .
\end{equation}
A basis change contributes a commutator of trace zero against
\(M_z\). With \(U=M_v\) in the power basis, continuity, the
product rule and cyclicity reduce the claim to
\(\Res_t\tr(U^i\,dU)=[i=-1]\).
For \(i\ge0\) the differential is integral. Write \(t=h(v)\)
and introduce an indeterminate \(Z\). Since \(\det(U-Z)\)
vanishes at \(t=h(Z)\) and \(\det U\) has order one, it is
\((t-h(Z))\) times a unit in \(k[[t,Z]]\). Thus, coefficientwise
in \(Z\),
\[
 \sum_{n\ge0}Z^n\Res_t
       \tr(U^{-1-n}\,dU)
 =\Res_t d_t\log\det(U-Z)
 =\Res_t\frac{dt}{t-h(Z)}=1 .
\]
This proves the identity even for inseparable extensions.
Apply it in each of the two copies of \(E\), using \(u\,db/du=b\).
Since
\(T_0=b/C\), the correctly normalized derived coefficient is
\begin{equation*}
 s(\Phi^{-1}M_\beta\Phi-M_C)=M_\gamma
                      \pmod{\frP_B^{-r+\Delta}} .            
\end{equation*}
It has odd leading coefficient and agrees with the ordinary rank-two coefficient through
\(\frP_B^{(1-r)/2}\) whenever \(2\Delta\ge r+1\).
\end{proof}

\begin{proposition}[Extension of the field character to the simple-character group]
\label{rev-even-simple-character}
The product of the rank-two field character, the norm pullback of the scalar twist and the Artin--Schreier stationary character extends to the full simple-character group of Proposition~\ref{rev-even-quartic-field}.
\end{proposition}
\begin{proof}
Set
\[
      \xi=\xi_0\,(\chi\circ N_{L/E})\,
                      \AS_{L,\Psi}(\beta)
                       \quad\text{on }L^\times .
\]
In \(F_0\) coordinates put \(\widetilde\beta=\Phi^{-1}M_\beta\Phi\), \(B=\End_E L\),
\(j=(r+1)/2\), and \(\xi_C=\chi\AS_E(C)\).
The quadratic approximating simple character \(\theta_C\) is
\(\xi_C\circ\det_E\) on \(U_B^1\) and the ordinary character of
\(C\) on \(U_{\mathfrak A}^{m+1}\). Indeed \(\xi_C\) is ordinary
on \(U_E^{(m+1)/2}\) at the differential \(C\,dT_0/T_0\), by
\(b=T_0C\) and integration by parts since \(m\) is odd.

On \(Y\in\frP_B^{m+1}\) the higher determinant term has
\(E\)-valuation at least \(m+1\), so the two definitions agree.
The defining-sequence recursion for \((\widetilde\beta,C)\) gives the character
\(\theta_C\,\psi_0(\tr((\widetilde\beta-C)(h-1)))\)
on
\[
          H^j=U_B^jU_{\mathfrak A}^{m+1},\qquad
          H^1=U_{L,\mathrm{true}}^1H^j .
\]
Here the \(L\)-action in \(F_0\)-coordinates is
\(\widetilde M_z=\Phi^{-1}M_z\Phi\). Its intersection with \(H^j\)
is exactly \(U_{L,\mathrm{true}}^j\). Indeed it is contained in
that subgroup by the lattice levels, and for \(z=1+x\),
\(v_L x\ge j\), the difference
\(\widetilde M_x-M_x\) has depth at least \(v_L x+\Delta\ge m+1\).
Apply \eqref{eq:quartic-field-restriction} with
\(L_x=M_x\) in these coordinates. Taking residues and using
\(d\log(T\beta)=d\log(T_0C)=du/u\) gives, for \(z=1+x\in U_L^j\),
\[
 \theta(z)=\xi_C(Nz)\,\Psi\Res_L
        x(\beta\,dT/T-C\,dT_0/T_0)
   =\xi_C(Nz)\,\Psi\Res_L x(\gamma\,du/u+d\gamma).
\]
For norm pullback, apply \eqref{eq:matrix-residue-totally-ramified}
with \(M_z\) the multiplication matrix over \(E\). The determinant
differential gives
\[
 \Res_E C\,d\log N_{L/E} z
   =\Res_E \tr_E(M_{C/z}\,dM_z)=\Res_L C\,d\log z .
\]
This proves \(\AS_E(C)\circ N_{L/E}=\AS_L(C)\) also when \(L/E\)
is inseparable. Integration by parts and \(2j>r\)
identify the \(d\gamma\) term with \(\AS_L(\gamma)(z)\).
Equivalently,
\begin{equation}\label{eq:stationary-bidirectional}
 \frac{\theta(z)}
 { \AS_L(\beta)(z)\,\chi(N_{L/E}z)}
       =\Psi\Res_L(\gamma x\,du/u).
\end{equation}
This calculation uses only the recursive determinant character
and the transport estimate, so it also recovers the ordinary
rank-two character in the inverse construction.

The given \(\xi_0\) has exactly this ordinary restriction.
Hence \(\xi\) agrees with the recursive character on the full
intersection. The defining-sequence extension theorem gives a
simple character on \(H^1\) with these values. The last assertion
of Lemma~\ref{lem:quartic-common-restriction} gives, for
\(x\in\pp_L^m\),
\begin{equation}
 \xi(1+x)=\Psi\Res_F
     \Tr_{L/F}(\beta x)\,dT/T . \label{rev-even-eq-3-starstarstar}
\end{equation}
The uniformizer still requires the Heisenberg normalization.
\end{proof}

\subsubsection{The determinant and recovery of the quadratic coefficient}

\begin{lemma}[Determinant and standard factor of the Fourier transform]
\label{rev-even-determinant-gj}
The restriction of the stationary field label to \(F^\times\) is the determinant. Its value at the ordinary coefficient, together with the ordinary additive phase, gives the standard local constant.
\end{lemma}
\begin{proof}
We use the raw arithmetic weight-normalized wild Fourier block \(W\)
of the tame induction \(R=\Ind_{E}^{k((1/b))}\sigma\),
where \(\sigma\) is the parameter of \(\chi\tau_0\).
For every \(r\), including one, realize the parameter
\(\rho\) of \(\tau_0\) at \(u=0\) by the canonical extension
of \cite[Theorem~2.2.2.2]{Laumon}. Indeed a power of Frobenius
centralizing inertia is scalar by irreducibility. Remove a
constant twist to obtain finite image, apply the retraction,
and restore that twist as a constant Weil line. Thus the germ
at \(u=\infty\) is tame with finite image up to this same twist.
Multiply by the Section~\ref{rev-odd-covariance} sheaf for \(\chi\),
including its tame and constant factors, and push by
\(b=b_0u^{-d}\), then extend by zero at \(b=0\).
Since \(r/2<m\), the twisted germ at \(u=0\) has pure
break \(m\). After the tame pushforward the break is
\(m/d>1\), so the Fourier transform is lisse on the finite
\(X\)-line. The opposite germ remains tame, of rank \(2d\).

Write \(D_0\) for this opposite tame germ. The two determinant identities in the proof of
Lemma~\ref{lem:even-rank-fourier-normalization}, for input rank
\(2d\) and source Swan \(s=2m\), give in phase
\[
 \begin{aligned}
 \det W(T)&=(-1)^{s-2d}B=B,\\
 \eps(W,dT/T)&=(-1)^{2d}\det D_0(b) B=\det D_0(b) B,
 \end{aligned}
 \qquad B=\eps_0(R,db).
\]
These identities use vanishing of the whole-line cohomology of
the Fourier transform of the zero extension and the determinant
of its origin stalk. For unitary input the same Gauss cancellation
as in that lemma gives the determinant modulus before weight removal
\[
                     q^{2d}q^{(s-6d)/2}=q^2 .
\]
Here irreducibility on inertia follows by Fourier inversion from
our given quartic parameter. Thus the weight correction \(q^{-1/2}\)
makes the block unitary. An unramified twist of \(\sigma\) of
value \(c\) on \(u\) passes through the totally ramified induction
and Fourier transform, and multiplies \(\xi\) by the unramified
character of value \(c\) on a uniformizer of \(L\). The determinant
at \(T\) and the logarithmic factor acquire \(c^4,c^s\), respectively,
in agreement with \(v_L T=4,\ v_L\beta=-s\). This restores the
general case. Reciprocity for the function \(b\) gives
\(\det D_0(b)=\det R(1/b)=\det\sigma(b)^{-1}\), since the tame
induction determinant contributes the square of the permutation
sign.

The induction constant in \(B\) is one for \(db\) by the proof of Lemma~\ref{lem:even-rank-fourier-normalization}
(or its square is one), and \(db=b\,du/u\). Hence
\[
 B=\det\sigma(b)\eps_E(\sigma,du/u),\qquad
                 \eps(W,dT/T)=\eps_E(\sigma,du/u).
\]
All epsilon factors here are at the unitary centre. The odd-rank-two type computation with scalar-leading \(\chi\)
gives
\[
 \eps_E(\sigma,du/u)=
 \xi_0(\beta)^{-1}\chi(N_{L/E}\beta/C^2)^{-1}
        \Psi\Res_E\Tr_{L/E}\gamma\,du/u
        \ \eps_E(\chi,du/u)^2 .
\]
This is the rank-two standard scalar-twist formula for the odd
minimal type in Lemma~\ref{lem:quadratic-high-scalar-gj}. Since \(m\) is odd,
\(\eps(\chi)=\chi(C)^{-1}\psi_E(C)\) by the exact centred
Tate integral. Write \(\xi_D=\xi_0(\chi\circ N_{L/E})\). Then
\[
 \eps_E(\sigma,du/u)=
 \xi_D(\beta)^{-1}\Psi\Res_L\beta\,du/u
 =\xi(\beta)^{-1}\psi_F(\Tr_{L/F}\beta).
\]
Here \(\Tr_{L/E}C=0\), the exponent changes by
\(\Res_L d\beta=0\) on replacing \(du/u\) by
\(dT/T\), and \(\AS_L(\beta)(\beta)=1\).
Since \(\det\sigma(b)=\xi_D(b)\) and \(b=T\beta\), the formula
for \(B\) gives \(\det W(T)=\xi(T)\).

For every finite constant extension and constant \(x\), the
Fourier stalk at \(X=x\) uses \(\sigma\AS_E(xb)\).
The added scalar has Swan at most \(d<m\) and changes the ordinary
centre to \(\beta_x=\beta(1+xT)\), since \(u\,db/du=b\). The
ratio of origin-stalk determinants at \(x\) and zero is
\[
 \xi_D(1+xT)^{-1}\AS_L(xb)(\beta_x)^{-1}
                =\xi(1+xT)^{-1}
\]
because \(xb\,d\log\beta_x+\beta\,d\log(1+xT)=x\,db\).
No determinant multiplier arises from the quadratic AS twist
on the rank-two input. Reciprocity for \((X-x)/X\) gives
\(\det W(1+xT)=\xi(1+xT)\). Norms of the linear units from
constant extensions generate a dense subgroup of all principal
units. The whole-line Fourier determinant is trivial on residual
units at infinity by reciprocity; removal of its tame Fourier
block gives \((\det D_0)|_{k^\times}^{-1}=\xi|_{k^\times}\).
This proves the determinant and the standard factor:
\[
  \det W=\xi|_{F^\times},\qquad
  \eps(z,W,\psi_F)=\xi(\beta)^{-1}\psi_F(\Tr\beta)
                                q^{s(1/2-z)} .
\]
The GJ calculation on the quartic Heisenberg type gives
the same answer if its scalar action on the even-valued subgroup
of \(L^\times\) is chosen to be \(\xi\). This is possible after
specifying its tame residue scalar and fixing an unramified
multiplier up to sign by the square of its uniformizer action.
Thus these factors fix the even-valued action but do not determine
the sign on a field uniformizer.
\end{proof}

\begin{lemma}[The standard functional equation on a quartic type]
\label{rev-even-standard-uniformizer}
Let \(\Lambda\) be the maximal simple type of a quartic supercuspidal
\(\pi\), with totally ramified type field \(D/F\), coefficient
\(\beta\), and level \(2m\), where \(m\) is odd. Assume the quadratic
approximation of Lemma~\ref{rev-even-derived-coefficient}.
Then \(\Lambda(\beta)\) is scalar and
\[
 \eps(z,\pi,\psi_F)=
   \psi_F(\tr_F\beta)\Lambda(\beta)^{-1}
       q^{2m(1/2-z)}.
\]
Together with the unit character and the central character, this
determines the scalar field action on \(v_D^{-1}(2\mathbb Z)\).
It has exactly two extensions to \(D^\times\), differing by the
unramified quadratic character.
\end{lemma}
\begin{proof}
Put \(s=2m\). Denote by \(E/F\) its ramified quadratic approximant field, by \(\gamma\) the approximating ordinary coefficient, by \(P\) the period-four radical, and set \(P_B^i=P^i\cap B\) for \(B=\End_E(D)\). The lower critical level \(r<s\) is odd, so \((r+1)/2\le m\). The recursive character on \(1+P_B^m\) is the product of \(\chi_E\circ\det_E\) and the trace with \(\beta-\gamma\); on \(1+P^{m+1}\) it is the ordinary character of \(\beta\). Applying the defining-sequence recursion to the repeated order shows that its character on the intersection with \(1+P^{m+1}\) has ordinary coefficient \(\gamma\). In particular for \(v_E t\ge(m+1)/2\), evaluate on \(\diag_E(1+t,1)\) in a splitting adapted to the two grades. It gives \(\chi_E(1+t)=\psi_F(\Tr_{E/F}(\gamma t))\). At \(v_E t\ge m\) this is trivial, since \(\gamma t\) is integral in the totally ramified quadratic field and its residue trace vanishes in characteristic two.

For \(Y\in P_B^m\), the trace and determinant over \(E\) have respective valuations at least \((m+1)/2,m\). This is the period-two chain over \(E\); in a basis of the two different parities the diagonal entries have the first bound and the total degree of every determinant term is at least \(2m\) in that chain. Thus \(\chi_E(\det_E(1+Y))=\psi_F(\tr_F(\gamma Y))\), including at the middle. The recursive action on \(1+P_B^m\) equals \(\psi_F(\tr_F(\beta Y))\).

On \(Q=P^m/P^{m+1}\) set \(b(y,z)=[T^0]\tr_F(\beta YZ)\). It is perfect: the leading term of \(\beta\) translates by \(-2m\), and on the four one-dimensional grades each successive arrow pairs with exactly one opposite trace-dual arrow with nonzero coefficient. The radical of \(b+b^t\) is the two-dimensional grade of \(P_B^m\). Indeed it is the kernel of the leading commutator with \(\beta\), the half-turn on the four grade lines; the centralizer gives exactly the two freely chosen coefficients of the \(E\)-linear grade. Its restriction as a bilinear form there vanishes: only the leading \(\gamma\) contributes, and the \(F\)-trace of the resulting integral \(E\)-endomorphism is zero in the residue field. Hence both \(b\)-annihilators of this subspace equal the subspace itself.

For an extended type \(\Lambda\), put \(S(y)=\psi_F(-\tr_F(\beta Y))\Lambda(1+Y)\). This is independent of the lift and has multiplier \(\Psi(b(y,z))\). On the radical, the recursive action equals the ordinary character and the restriction of \(b\) vanishes, so \(S(y)=I\). Its inverse average on \(Q\) therefore is a strictly positive scalar multiple of the identity, by orthogonality on the radical. We apply the standard Godement--Jacquet equation to any pair of type vectors and the inverse ordinary test on \(1+P^{m+1}\). The Fourier support is exactly \(\beta+P^{-m}=\beta(1+P^m)\) and the variable Fourier and matrix factors give this average followed by \(\Lambda(\beta)^{-1}\). The fixed Fourier phase is \(\psi_F(\tr_F\beta)\). The original is the vector pairing times a positive measure. The functional equation for all pairs and unitary normalization
show that \(\Lambda(\beta)\) is scalar and give the stated formula.
The entire subgroup of elements of even \(D\)-valuation acts scalarly: the units \(k^\times U_D^1\) are scalar, the central \(T\) has valuation four, and \(\beta\) has valuation \(-2m\equiv2\bmod4\). Extending this scalar to a character of \(D^\times\) requires one square root, hence precisely two possibilities. Both occur in the restriction of the type: a uniformizer interchanges the two complementary arrow lines on the Heisenberg quotient, so its operator is nonscalar and its square is scalar.
Choose a \(J^1\)-invariant Hermitian form, linear in its first variable, and a unit vector \(v\) in the first arrow weight line. For a uniformizer \(u\), put \(A=\Lambda(u)\) and \(A^2=c_u I\). Since \(A\) normalizes the irreducible \(J^1\)-representation, Schur's lemma gives \(A^*A=|c_u|I\). Its normalized image of \(v\) is a unit weight vector for the complementary arrow subgroup, so
\[
 |\langle Av,v\rangle|=|c_u|^{1/2}q^{-1/2}.
\]
Indeed averaging its rank-one weight projector over the first arrow subgroup gives squared overlap \(q^{-1}\). For either square root \(c_u^{1/2}\), the operator \(A/c_u^{1/2}\) is a Hermitian involution. Consequently
\[
 \bigl(\sqrt q\,\langle Av,v\rangle\bigr)^2=c_u,\qquad
 \sqrt q\,\langle A^{-1}v,v\rangle
       =\bigl(\sqrt q\,\langle Av,v\rangle\bigr)^{-1}.
\]
Thus the normalized full coefficient selects one extension. In the unitary normalization it equals the phase of the coefficient. The invariant form is unique up to positive scale and the unit weight vector up to phase, so neither choice changes this value. The sign still depends on the prescribed polarization and arithmetic orientation; the standard factor alone does not determine it.
\end{proof}

\begin{proposition}[Recovering the rank-two coefficient from the quartic type]
\label{rev-even-recover-input}
Let $\pi$ be a quartic supercuspidal with $t(\pi)=1$ and scalar-minimal even Swan conductor greater than four. Its maximal simple type recovers a quadratically ramified coefficient on the tame inverse trait. Its recursive character recovers the corresponding lower field character on principal units.
\end{proposition}
\begin{proof}
By Proposition~\ref{prop:quartic-automorphic-self-twists} its parameter
field \(D/F\) is totally ramified of degree four. The representation
space of the stratum is therefore a single \(D\)-line, with lattice
chain given by its fractional ideals. By
Lemma~\ref{rev-even-automorphic-minimum} the level on that chain
is \(s=4l+2\ge6\). Write \(\beta\) for its coefficient and
\(\theta_\pi\) for its simple character. Put \(X=T^{l+1}\beta\),
of field depth two; write \(P\) for the endomorphism radical of the chain of all fractional \(D\)-ideals. Among \(p\in T\OO_F\) and
\(n\in T\OO_F^\times\), approximate \(X^2\) by \(pX+n\)
to maximal depth and set
\[
 b_0=(X^2+pX+n)/T,\qquad t=v_D(b_0),\qquad u=s-t .
\]
By Lemma~\ref{lem:quartic-common-restriction}, \(t\) is positive
and odd, \(k_0=-u\), and simplicity gives \(u>0\).
The basis \((1,X,b_0,Xb_0)\) has weights \((0,2,t,t+2)\).
Let \(E=F[x]\), \(x^2+px+n=0\), act by the companion on the
two pairs. Write \(\gamma=T^{-l-1}M_x\),
\(B_E=\End_E(D)\), \(P_E^j=P^j\cap B_E\).
The two nonzero columns of \(\beta-\gamma\) are
\(T^{-l}b_0,T^{-l}b_0^2\).

For the first derived coefficient, write
\(b_0^2=a_0+a_1 b_0\) in these pairs, reading the coefficients
as elements of \(E\). Thus \(v_E(a_0)=t\),
\(v_E(a_1)>t/2\), since the two summands have opposite valuation
parities. The block corestriction of Lemma~\ref{rev-period-approx} satisfies
\(s_E(a\partial)=a/x\), where \(\partial\) extracts the
\(x\)-coefficient; this follows by testing the last-column matrix
on \(1,x\). Hence exactly
\[
 s_E(\beta-\gamma)= (T^{-l}/x)
                     \begin{pmatrix}0&a_0\\1&a_1\end{pmatrix}.
\]
The matrix in parentheses has an irreducible quadratic polynomial
of Newton slope \(t/2\), and its quadratic field uniformization
has odd valuation \(t\). On the inherited period-two \(E\)-chain
the displayed derived coefficient has odd minimal level \(u\).
The equivalence criterion for derived strata in the maximal
simple-character recursion therefore gives critical level \(u\)
and the two groups
\[
 H^1=U_D^1(1+P_E^{(u+1)/2})(1+P^{s/2+1}),\qquad
 J^1=U_D^1(1+P_E^{(u+1)/2})(1+P^{s/2}).
\]
The quotient \(J^1/H^1\)
is the four degree-\(s/2\) arrows modulo the two \(E\)-linear
arrows, one finite Heisenberg pair. In particular the original
extended type has scalar restriction \(\theta_\pi\) on all
\(U_D^1\).

Put \(d=2l-1\), \(b=T\beta=T^{-l}X\).
Choose \(\ell\in k^\times\) so that \(b=\ell z^{-d}\) for some
\(z\in D\) of depth two; choose its leading digit and use the odd
power automorphism on principal units. The trait \(K=k((z))\)
has tame degree \(d\) over \(k((1/b))\), and \(D/K\) has degree two.
Set \(T=z^2U\). Then
\[
 b_0=\ell^2 U^d+
      \ell z U^l\frac{p(z^2U)}{z^2U}
        +\frac{n(z^2U)}{z^2U}.
\]
The partial derivative in \(U\) is a unit: its first term has
nonzero derivative at the residue, and the remaining terms have
derivatives divisible by \(z\). By Hensel let \(U_0(z)\) be the
unit solution of the same equation with right-hand fibre \(b_0=0\)
and the same constant. Then \(v_D(U-U_0)=t\), and
\[
 T_0=z^2U_0,\quad x_0=\ell zU_0^l,\quad
 \beta_0=b/T_0,\quad v_D(\beta-\beta_0)=-u .
\]
The defining equation gives \(x_0^2+p(T_0)x_0+n(T_0)=0\);
\(x_0\) is a uniformizer of \(K\). Thus \(T\mapsto T_0\),
\(x\mapsto x_0\) is an isomorphism \(\iota:E\longrightarrow K\)
of equal-characteristic local fields, and
\(\iota(T^{-l-1}x)=\beta_0\). The coefficient
\(\delta=\beta-\beta_0\) generates the quadratic \(D/K\)
by its odd valuation and is its odd minimal coefficient.

Let \(j=(u+1)/2\). Let \(\chi_E\) be the field-determinant character
of the repeated \(\gamma\)-step in the simple character.
It is ordinary with coefficient \(T^{-l-1}x\) for \(dT/T\)
on \(U_E^{l+1}\), by applying the ordinary restriction on
\(1+P^{s/2+1}\) to \(\diag_E(1+y,1)\).
Transport it by \(\iota\) and set
\[
 \chi=\iota_*\chi_E\,\AS_\Psi(-\beta_0),\qquad
 \Theta=\theta_\pi|_{U_D^1}\,\AS_\Psi(-\beta).
\]
Then \(\chi\) has ordinary coefficient \(\beta_0\) for \(dz/z\)
on \(U_K^{l+1}\), because
\(d\log(T_0\beta_0)=d\log b=d\log z\); the integration
by parts on strict upper-half units is the one in Section~\ref{rev-odd-covariance}.
It has Swan \(s/2\). On the whole \(U_D^j\), including its
first digit, one has
\begin{equation}
 \frac{\Theta(1+y)}{\chi(N_{D/K}(1+y))}
       =\Psi\Res_D\big(\delta y\,dz/z\big).
                                                                    \label{rev-even-eq-7-star}
\end{equation}

On the underlying filtered
\(k\)-space of \(D\), let \(I\) send the coefficients in \(F\)
of the split basis \((1,X,b_0,Xb_0)\) by \(T\mapsto T_0\)
and the basis itself to \((1,x_0,b_0,x_0b_0)\).
This is a filtered bijection; the basis $(1,x_0,b_0,x_0b_0)$ is the pair basis
for \(K(b_0)/k((T_0))\), as \(b_0\) has odd valuation.
Both \(I-1\) and \(I^{-1}-1\) raise valuation by at least \(t\):
\(T/T_0-1\) has depth \(t\), \(X/x_0=(T/T_0)^l\), and the four
basis terms have distinct valuation classes. For \(y\in\pp_D^j\), \(L_y=I^{-1}M_yI\) is \(E\)-linear,
\(L_y-M_y\in P^{v_D(y)+t}\), and
\(\iota(\det_E(1+L_y))=N_{D/K}(1+y)\), including multiplicities.
Thus \eqref{eq:stationary-bidirectional} applies with
\((T_0,C,\gamma,u,\Phi)=(T_0,\beta_0,\delta,z,I^{-1})\)
in the notation of that formula. This is \eqref{rev-even-eq-7-star}.

Thus the principal character \(\Theta/(\chi\circ N_{D/K})\)
satisfies the odd quadratic type law throughout the required
subgroup. Below that subgroup its principal values are supplied
by the original simple character. By
Lemma~\ref{rev-even-standard-uniformizer}, the central character
and the standard factor prescribe the remaining scalar action
at valuations four and \(-2m\), respectively. These generate
\(2\mathbb Z\), leaving two uniformizer values differing by sign.

We verify compatibility with the forward construction on this
same chain. Starting there, use \(f_T\) from
Proposition~\ref{rev-even-quartic-field} for the maximizing
polynomial and take \(z\) equal to the original tame parameter.
The original \(T_0/z^2\) solves the equation for \(U_0\) with
the prescribed residue, hence is the Hensel solution. Both
transports \(\Phi\) and \(I^{-1}\) now go from the \(T_0\)
structure to the \(T\) structure and differ relatively by
\(R\in1+P^t\). In particular the two quadratic actions and
their coefficients are conjugate by \(R\).

For clarity, write \(\Gamma\) for the first transported
quadratic coefficient. The two groups \(H^j\) coincide, since
\(j+t\ge m+1\). For \(1+A\in1+P_E^j\) in the first action put
\(B=RAR^{-1}-A\in P^{j+t}\). The first recursive character
at \(1+A+B\) differs from its value at \(1+A\) by
\(\psi_F(\tr_F(\beta B))\), since the cross term has grade
at least \(2j+t-s=1\) after pairing. In the second recursion
the determinant part at \(1+A+B\) is unchanged by transport,
and the two correction traces differ by exactly
\[
 \tr_F\big((\beta-R\Gamma R^{-1})(A+B)
                  -(\beta-\Gamma)A\big)=\tr_F(\beta B).
\]
The characters thus agree on \(H^j\), and their specified
principal field values agree on \(U_D^1\). This permits the
companion basis in the aligned integral without changing the
forward simple character.
\end{proof}

\subsection{Scalar twists and the boundary of determinant stability}

\subsubsection{The standard period and boundary stability}

\begin{lemma}[Scalar twists of the standard period]
\label{rev-even-native-scalar}
The automorphic functional equation expresses every scalar twist in the two endpoint characters and the ordinary additive phase.
\end{lemma}
\begin{proof}
For a scalar character \(\mu\) let \(h=\Sw\mu\), take its ordinary coefficient \(C\) for \(dT/T\), and put \(C=0\) for tame \(\mu\). Let \(\lambda_{\rm ev}\) denote the scalar field action on the even-valuation subgroup. Write \(D_C=\beta+C\) and \(N=N_{D/F}\). If \(2h<m\), then
\[
 \eps(z,\pi\mu,\psi_F)=
    \psi_F(\tr\beta)\lambda_{\rm ev}(D_C)^{-1}
                  \mu(ND_C)^{-1}q^{2m(1/2-z)} .
\]
Indeed on \(1+P^m\) the determinant twist is exactly its linear ordinary trace: the trace has valuation at least \(\lceil m/4\rceil>h/2\), and the other characteristic coefficients have valuation at least \(\lceil m/2\rceil>h\). For tame characters determinants on this subgroup are principal. The compact integral on \(1+P^m\) therefore has the identical finite average after shifting the shell from \(\beta\) to \(D_C\); the constant Fourier phase agrees because the matrix trace of a scalar on a four-dimensional space is zero. All endpoint actions are scalars.

If \(2h>m\), then the exact answer is
\[
 \eps(z,\pi\mu,\psi_F)=
 \psi_F(\tr\beta)\lambda_{\rm ev}(D_C)^{-1}
 \mu(ND_C/C^4)^{-1}\eps(z,\mu,\psi_F)^4 .
\]
We use the same additive matrix test on \(1+P^{2h+1}\), now with inverse ordinary coefficient \(D_C\). Its dual is exactly \(D_C(1+P^{2h})\), since \(v_DD_C=-4h\). On the original support \(\mu\circ\det\) is ordinary with coefficient \(C\): the trace has degree \(>h/2\) over \(F\) and every higher characteristic coefficient has valuation \(>h\). Compare with the Godement--Jacquet factor of the one-dimensional representation \(\mu\circ\det\) on \(\GL_4\), using its corresponding test with coefficient \(C\). On the entire common variable \(1+Y\in1+P^{2h}\), the source type acts by the scalar \(\psi_F(\tr\beta Y)\) since \(2h\ge m+1\). This cancels the difference of the two variable Fourier phases exactly. The factor \(\mu(\det(1+Y))\) stays intact in both integrals even on their middle grade.

The two constant determinant absolute values and additive lattice volumes agree since \(D_C/C\) is a field principal unit. Only the constant phases and displayed field and determinant values remain. These reference integrals have nonzero originals, so their dual quotient is valid. By multiplicativity (or the four unramified exponents in the Langlands quotient of the principal series) the reference epsilon is \(\eps(z,\mu,\psi_F)^4\): the four spectral shifts sum to zero and the rank-one factors have no Euler terms. This proves the formula uniformly. Since \(m\) is odd, the ranges cover every scalar character.

For each chosen inverse datum this gives a compatible extended quartic type. Take an extension of the constructed simple character and Heisenberg representation. A field eigencharacter agrees with the prescribed \(\xi\) on principal units. Twist the extension through \(J/J^1=D^\times/U_D^1\) by the ratio of \(\xi\) and that eigencharacter. The resulting type then agrees with \(\xi\) on the whole even-valuation subgroup, hence on \(F^\times\) and at \(\beta\). Conversely either extension of the scalar action on that subgroup can be used as the \(\xi\) in the backward formula, supplying the tame and uniformizer parts of the odd quadratic label. Lemma~\ref{rev-even-determinant-gj} proves the determinant and standard comparison for those fixed choices. Changing the extension by the unramified quadratic character preserves these scalar comparisons: the two possible endpoint valuations are \(-2m\) and \(-4h\), both even.
\end{proof}

\begin{lemma}[Tame twists and twists of Swan one]
\label{rev-even-tame-and-first}
At every higher even minimum, the determinants and scalar local factors of the two quartic candidates agree for twists of Swan at most one.
\end{lemma}
\begin{proof}
Retain the preceding notation, with strictly normalized weight-zero
raw local transform \(W\) of \(R\) and the matched even-valued field
action of the type. Lemma~\ref{rev-even-standard-uniformizer}
determines this action from the standard factor and determinant.
Lemma~\ref{rev-even-native-scalar} gives the twisted period. Take \(Q\) dual
to the quadratic Fourier test attached to \(\chi^{-1}\) on
the same degree-\((m-2)\) tame cover. Let \(R_2\) be the induction of \(\chi^{-1}\) on that
cover. Over splitting constants the \(d=m-2\) diagonal terms
of \(R\otimes R_2\) on the cover have Swan \(r\), and the
\(d(d-1)\) other terms have Swan \(2m\) since the top scalar
digits differ by coprimality of \(m,d\). Dividing by the tame
index gives Swan \(r+2m(d-1)\). Apply Fourier inversion to
the product on the affine line, using the virtual input of
Lemma~\ref{rev-even-determinant-gj}. Its compact Euler
characteristic is the negative of this Swan on the input
torus. The output has rank \(2m^2\), with tame--wild cross
terms of total Swan \(4md\). Thus
\[
 \Sw(W\otimes Q^\vee)=2m^2-4md+r+2m(d-1)=2m+r<4m .
\]
The computation uses only conductors.
Since \(W\) is irreducible and \(Q\) has odd Swan \(m\),
Lemma~\ref{lem:tame-tensor-drop} yields
\[
 D_W(\nu)=D_Q(\nu)^2=\nu(N_{E/F_0}C)^{-2}
                    =\nu(N_{L/F}\beta)^{-1}
 \qquad(\nu\text{ tame}).
\]
Here we identify \(T_0\) with \(T\). The quadratic standard
formula gives the middle value. For the last equality,
\(\Phi M_C\Phi^{-1}\) and \(M_\beta\) differ multiplicatively
by \(1+\frP^\Delta\), so their determinants agree modulo
principal units. The quartic Godement--Jacquet coset
\(\beta(1+\frP^m)\) gives precisely the same variation.

Writing the positive part as
\(\chi_x=\AS_\Psi(x/T)\), local Fourier translation
replaces \(b\) by \(b'=b+x\), taking precisely \(W\) to
\(W\chi_x\); the raw arithmetic Fourier sign is unchanged.
Write \(b'=b_0(u')^{-d}\) by the unique nearby odd root, so
\(k((u'))=E\). The same lower-rank representation in this
coordinate has ordinary scalar and minimal coefficients
\(C'=(b'/b)C,\ \gamma'=(b'/b)\gamma\), since
\(du'/u'=(b/b')du/u\); its field label \(\xi_D\) is unchanged.
Consequently
\[
 \beta'=\beta+x/T,\qquad b'/\beta'=T,\qquad
 \xi'=\xi_D\AS_L(\beta')
                =\xi(\chi_x\circ N_{L/F}).
\]
Lemma~\ref{rev-even-determinant-gj}, applied to the translated data, gives \(\eps(W\chi_x)=\xi'(\beta')^{-1}\psi_F(\Tr\beta')\).
For the physical twist the addition of the scalar \(x/T\) does
not change any commutator or the half-level alternating form.
For \(Y\in\frP^m\) its determinant twist contributes the
ordinary phase of \((x/T)Y\): all second and higher invariant
polynomial terms are of \(F\)-valuation at least
\(\lceil m/2\rceil>1\), and the trace of \(Y\) is in \(\pp_F\).
Thus the same GJ box and middle average with shifted coefficient
\(\beta'\) give this precise factor of the twisted representation,
whose even-valued action is \(\xi'\). We apply the preceding tame
comparison to the translated block to allow all tame and
unramified parts of the Swan-one scalar.
\end{proof}

\begin{lemma}[Stability at twice a half-integral break]
\label{rev-even-boundary-stability}
Let \(V\) be four-dimensional and irreducible on inertia, of half-integral break \(b\) in characteristic two.  If \(\mu\) has Swan conductor \(h=2b\) and ordinary coefficient \(c\), then
\[
  \eps_F(V\mu)=\det V(c)^{-1}\eps_F(\mu)^4.
\]
For the higher-even compact type of Proposition~\ref{rev-even-simple-character}, the Godement--Jacquet period for the same \(\mu\) has this value.
\end{lemma}
\begin{proof}

\noindent\proofstep{1}{The dual lattice}\hypertarget{proofstep:2416264}{}  Let \(\mu\) have
Swan \(h>m/2\) and ordinary coefficient \(c\in F\).
We use the period-four GJ test on \(1+\frP^{2h+1}\).
On this group \(\mu(\det(1+Y))=\psi_F(c\,\tr Y)\):
the trace has depth at least \(\lfloor h/2\rfloor+1\), and
the other elementary symmetric functions have depth at least
\(h+1\). The type acts by the ordinary \(\beta\) character.
By the trace-dual lattice identity the dual support is
\[
         c+\beta+\frP^{-2h}
           =(c+\beta)(1+\frP^{2h}).
\]

\noindent\proofstep{2}{Cancellation on the common lattice}\hypertarget{proofstep:2416812}{}  Compare with the scalar principal-series reference with four
trivial inducing characters, whose dual Fourier support is \(c(1+\frP^{2h})\). One may take its spherical pairing:
on the original group it is one before the scalar twist, and
on the dual it is one on \(1+\frP^{2h}\) with the central
value at \(c\). For the source the scalar
\(\Lambda(c+\beta)\) is its specified even-valued field action.
The source on \(1+\frP^{2h}\) is again ordinary since
\(2h\ge m+1\); its factor there cancels the variable extra
\(\beta\) Fourier phase. Hence the scalar determinant integrals
on \(1+\frP^{2h}\) are \emph{identical}, with their middle Gauss factor retained in either parity of \(h\).
The prefactors have equal absolute Jacobians and spectral powers.
The reference is nonzero by its functional equation. At the centre,
\[
 \eps(\pi\mu)=
  \xi(c+\beta)^{-1}\psi_F(\Tr\beta)
  \mu\big(N_{L/F}(c+\beta)/c^4\big)^{-1}\eps(\mu)^4 .
\]

\noindent\proofstep{3}{The norm at and above the boundary}\hypertarget{proofstep:2417843}{}  For \(h>m\), the unit \(\xi(1+\beta/c)\) has trivial ordinary
trace since \(\beta^2/c\) is in \(\pp_L\). In
\(N(1+\beta/c)\) only the linear trace matters on the scalar
character, giving \(\mu(N(1+\beta/c))=\psi_F(\Tr\beta)\).

At \(h=m\) the same equalities hold. The integral \(\beta^2/c\)
has residue trace zero because \(L/F\) is totally ramified
quartic in characteristic two. The second invariant polynomial
of \(\beta/c\), of potential \(F\)-depth \(h\), has zero top
coefficient. Indeed the leading matrix of valuation \(2m\)
acts by a half-turn on the four residue lines, with the same
square scalar on both two-cycles, so its characteristic polynomial
is a fourth power after purely inseparable base change. Equivalently
divide by the unique radicial \(T^{m/2}\): all four conjugate
residues are identical in the totally ramified field, also
counting inseparable multiplicity. Thus the norm expansion again
has only the linear trace at the required precision. The
physical answer throughout \(h\ge m\) is
\[
  \det W(c)^{-1}\eps(\mu)^4.
\]

\noindent\proofstep{4}{The Weil-side boundary factor}\hypertarget{proofstep:2418966}{}  For \(h>m\) strict determinant stability immediately gives that
last answer. At \(h=m=2b\), \(b=m/2\) half-integral, the following
argument works for any rank-four irreducible-inertia representation
\(V\) of break \(b\) in characteristic two. After an unramified
twist use its own finite Galois quotient \(G\), write \(P\) for
wild inertia, and \(Z\) for its nontrivial last ramification group.
The group $Z$ is central in this faithful quotient: it commutes with
\(P\) by lower commutators, hence acts on \(V\) by scalars.
The \(P\)-action is irreducible.

One can choose a central-weight Brauer expression
\(V=\sum n_H\Ind_{W_M}^{W_F}\lambda_M\) in which
every ramification index \(e(M/F)\) is divisible by four.
To see this, first express the trivial representation by integral
Brauer induction from linear characters of elementary subgroups
\(J\), then tensor with \(V\). Decompose \(\Res_J V\)
into irreducibles and use monomiality of those elementary groups
(a direct product of a cyclic group and a prime-power group).
A linear inducing character of such a constituent comes from a
subgroup \(K\subset J\) on which \(V\) contains a line, \emph{before}
multiplication by the Brauer linear character on \(J\). Project to
the central weight of \(Z\) as in Section~\ref{rev-odd-variation}. Every surviving term is
induced from \(H=KZ\), with \(\lambda_M\) nontrivial on \(Z\);
and that same line in \(V\) is still stable under \(H\), since
\(Z\) acts scalarly. Hence \(\Res_{P\cap H}V\)
contains a character. Frobenius reciprocity and irreducibility
of the four-dimensional \(V|_P\) imply \([P:P\cap H]\ge4\),
and this index is a power of two dividing \(e(M/F)\).
The Brauer-twist step requires only the character of \(P\cap H\) displayed above; the final twisted character need not occur in \(\Res_H V\).

For a term write \(e=e(M/F)\). All ramification of the permutation
of the cosets occurs strictly below \(b\), since all conjugates
of \(H\) contain \(Z\). Let \(j=\psi_{M/F}(b)\) and
\(n=\psi_{M/F}(h)\). The inducing character has Swan \(j\),
and the pulled scalar \(\mu_M\) has Swan \(n\), by Herbrand
above the last break of the intermediate extension. Because
\(M/F\) is wildly ramified and the last break is less than \(b\),
its convex Herbrand function satisfies \(2j<n\) and is linear
of slope \(e\) on \([b,h]\). Set \(i=n-j=e b\).

For any \(x\in\pp_M^i\),
\[
          N_{M/F}(1+x)\equiv1+\Tr_{M/F}x
                                     \pmod{\pp_F^{h+1}} .
\]
Indeed divide all conjugates of \(x\) by the unique purely
inseparable \(T^b\) in an algebraic closure. They become
integral, and within each residue embedding their leading
residue is constant. Each of these residue embeddings occurs
with multiplicity \(e\), divisible by four. The polynomial of
these residues is therefore a fourth power, so in particular
its second elementary coefficient is zero. Terms of degree
at least three have valuation \(>h\). The trace is in the ordinary
domain of \(\mu\) since its integral valuation is at least
\(\lceil b\rceil=(m+1)/2\). Thus \(\mu_M(1+x)\) equals exactly
the ordinary phase of \(cx\) with pulled-back differential
\(dT/T\) on \(U_M^{n-j}\). Comparing with a midpoint ordinary
coefficient \(c_M\) for \(\mu_M\) shows \(c_M/c\in U_M^{j+1}\)
by trace-duality of the rank-one additive character. Strict
rank-one stability on \(M\) now gives
\[
       \eps_M(\mu_M\lambda_M)
          =\lambda_M(c)^{-1}\eps_M(\mu_M).
\]
On \(F\), \(\Ind1\) has all slopes strictly below
\(b=h/2\), so its twist by \(\mu\) has the strict determinant
formula. Induce the displayed identity, using
\(\det\Ind\lambda_M
 =\det\Ind1\cdot\lambda_M|_{F^\times}\);
the induction constants cancel in the relative ratio. Summing
the Brauer expression yields
\[
          \eps_F(V\mu)=\det V(c)^{-1}\eps_F(\mu)^4
                    \qquad(h=2b=m\ \mathrm{odd}).
\]
This proves the boundary comparison and retains arbitrary
tame and unramified components of the scalar.
\end{proof}

\subsubsection{Even and intermediate odd scalar conductors}

\begin{proposition}[Scalar tests of positive even Swan]
\label{rev-even-even-scalar}
Every scalar test of even Swan has the same local factor on the higher even compact type and its Fourier parameter.
\end{proposition}
\begin{proof}
Write \(s=2m>4\) and \(d=m-2\), as in Section~\ref{rev-section-A20}, and use the canonical
extension of the parameter of \(\tau_0\) in Lemma~\ref{rev-even-determinant-gj}.
Its germ at \(u=\infty\) is semisimple with finite tame inertia.
Realize this very germ by a rank-two tame torus sheaf \(P\).
On each orbit of inertia characters choose a basis diagonalizing
the returning Frobenius. Extend each line by the Kummer sheaf
in \(1/u\) with that character at infinity and the prescribed
Frobenius multiplier, then induce back on constants. Thus the two models agree at \(b=0\)
and have the same tame Fourier terms at \(X=\infty\). Write
\(\rho\) for the parameter of \(\tau_0\), \(\omega_*=\det P\),
\(\xi_D=\xi_0(\chi\circ N_{L/E})\) and
\(\xi=\xi_D\AS_L(\beta)\); hence
\(\det(\rho\chi)=\omega_\rho\chi^2\). Reciprocity for \(u\) and
for constants shows
\(\delta=\omega_\rho/\omega_*\) is trivial on \(u^\mathbf{Z}k^\times\),
because the two lower globalizations agree on the entire opposite germ.
Write \(W_*\) for the wild Fourier block of
\(R_*=\Ind_E(\chi P)\), and
\(R=\Ind_E(\chi\rho)\) for the source.

First take a scalar \(\mu\) with positive even Swan \(h\) and
trivial tame and uniformizer parts. Its finite-unit globalization
is lisse on the finite \(X\)-line. Write \({j_{\rm d}}'=h-1\) (an odd integer)
and \(c(z)=\sum_{\lceil(h+1)/2\rceil\le i\le h}c_i z^{-i}\),
\(b=zc(z)\); use the centred scalar coefficient here
and \(c_h\ne0\). Section~\ref{rev-odd-even-scalar} gives the inverse Fourier infinity germ
\[
 H_\mu=\Ind_{Z/B}
          (\unr(g)\,\mu_z\AS(c(z))) ,
 \qquad [Z:B]={j_{\rm d}}',
\]
with its Gaussian \(g\). The transform is lisse on
the finite \(b\)-line; the only wild input is the polynomial at
infinity of slope \(h>1\). On applying Fourier integration to
\(\widehat{\mathcal{R}}\otimes\mu\) and the same for the reference,
the equal opposite tame germs on the \(b\)-line and equal
Fourier tame germs on the \(X\)-line cancel. The finite \(X\)-line
is lisse. Thus
\begin{equation}
 \frac{\eps(W\mu,dT/T)}{\eps(W_*\mu,dT/T)}
  =\frac{B}{B_*}
       \frac{\eps_0(RH_\mu,db)}{\eps_0(R_*H_\mu,db)},
 \qquad B/B_*=\det W(T)/\det W_*(T).
                                                                    \label{rev-even-eq-14-1}
\end{equation}
The last factor \(B/B_*\) in the conversion from \(dX\) to
\(dT/T\) has been established independently by the one-block
calculation. This quotient calculation applies to virtual
differences termwise.

Let \(M_i\) be the components of \(E\otimes_B Z\),
\(L_i=LM_i\); \(L_i\) is a field because \(M_i/E\) is odd tame
after a constant extension and \(L/E\) is totally ramified
quadratic. Write \(e_E={j_{\rm d}}'/\gcd({j_{\rm d}}',d)\), \(e_Z=d/\gcd({j_{\rm d}}',d)\)
for their relative ramification indices. The scalar product
\(\Theta=\chi_{M_i}\,(\mu_z\AS(c(z)))_{M_i}\)
has Swan equal to the larger of \(m e_E,h e_Z\).
Equality would imply \(2h=m\), impossible. Thus its break
strictly exceeds the lower rank-two break \(r e_E/2\).
At the strict ordinary cutoff its coefficient relative to
\(db/b=du/u\) is \(Y_0=C+c(z)\). This follows by the ordinary
norm and AS computations of Section~\ref{rev-odd-even-scalar}, since twice that cutoff
exceeds the two scalar Swans; trace-folding along the odd tame
maps preserves the differential.

Write \(Y=\gamma+Y_0=\beta+c(z)\).
With the lower rank-two scalar-dominant standard formula the ratio
for the two components, at \(db\), is
\begin{equation}
 \delta(N_{M_i/E} b)\ 
 \xi_0(N_{L_i/L}Y)^{-1}\omega_*(N_{M_i/E}Y_0)
 \Psi\Res_{M_i}
          \Tr_{L_i/M_i}\gamma\,du/u\
 \Theta(N_{L_i/M_i}Y/Y_0^2)^{-1}.
                                                                    \label{rev-even-eq-14-2}
\end{equation}
Indeed the factor has \(\eps(\Theta)^2\), including any
scalar midpoint; the tame rank-two reference has the same
factor by determinant stability, so it cancels. The unramified Gaussian \(g\) in \(H_\mu\) also cancels: its exponent
on each component is the same for the two rank-two factors by
their equal dominant scalar break. The induction constants
cancel since ranks agree. Put \(h_i=\max(me_E,he_Z)\).
For \(r>1\) the tame calculation of
\S\ref{rev-section-B19} gives the coefficient \(\gamma\)
and the norm pullback of \(\xi_0\) times the unramified
character of value \((-1)^{f_i-1}\delta_{e_E,k_i}\), where
\(k_i\) is the residue field of \(M_i\) and \(f_i=[k_i:k]\).
Indeed the rank is two and \(e_E\) is odd. The new coefficient
has odd pole \(re_E\), and the norm label is ordinary from
\((re_E+1)/2\) by the trace bound there. The sign is evaluated
at \(Y\) of \(L_i\)-valuation \(-2h_i\), so contributes one.

At \(r=1\) we can keep the full tame and unramified parts of
\(\xi_0\) by computing the ratio directly. The restricted
rank-two break is \(e_E/2\), while \(h_i\ge3e_E\).
Strict determinant stability for the rank-zero difference of
the two blocks gives
\(\delta(N_{M_i/E}(b/Y_0))\), since \(db=b\,du/u\).
To compare with \eqref{rev-even-eq-14-2}, put \(y=\gamma/Y_0\).
Then \(v_{L_i}(y)=2h_i-e_E\ge5e_E\), so
\(N_{L_i/L}(1+y)\in U_L^5\) is killed by \(\xi_0\).
In \(N_{L_i/M_i}(1+y)\) the trace has valuation at least
\(\lceil(2h_i-e_E)/2\rceil>h_i/2\) and the norm of \(y\)
has valuation \(2h_i-e_E>h_i\). Pairing with \(Y_0\) leaves
just the additive trace of \(\gamma\), cancelling the displayed
phase. Finally \(N_{L_i/L}Y_0=N_{M_i/E}Y_0\) by base change
of multiplication determinants, and \(\xi_0|_{E^\times}=\omega_\rho\).
This gives precisely the same ratio, including for inseparable
\(L/E\).

Write \(Q=\Psi\Res_L\gamma\,du/u\).
The untwisted one-block ratio is
\[
 B/B_*=\delta(b)\xi_0(\beta)^{-1}\omega_*(C)\,Q\,
                       \chi(N_{L/E}\beta/C^2)^{-1}.
\]
Multiplying \eqref{rev-even-eq-14-2} over all components and by this factor, the
trace phase is \(Q^{1+{j_{\rm d}}'}=1\); \(\delta(b)=1\).
The first endpoint identity, from the monic equation in \(1/z\),
is
\[
 \beta\prod_{z:\,zc(z)=b}Y
        =\frac{b^h}{c_h}\big(\beta+c(T)\big)
\]
and likewise \(C\prod_z Y_0=(b^h/c_h)(C+c(T_0))\).
These identities include all components simultaneously.
The common factor \(b^h/c_h\) is killed by \(\delta\).
Put \(c=c(T)\), \(c_0=c(T_0)\). All terms in \eqref{rev-even-eq-14-1} now give
\begin{equation}
 \frac{\eps(W\mu)}{\eps(W_*\mu)}
  = \xi_D(\beta+c)^{-1}(\chi^2\omega_*)(C+c_0)
                    \big[\mu_z\AS(c(z))\big](P_z)^{-1},
 \quad
 P_z=\frac{\prod_iN_{L_i/Z}Y}
             {\prod_iN_{M_i/Z}Y_0^2}.                              \label{rev-even-eq-14-3}
\end{equation}

For the second norm a two-variable proof handles wild or inseparable
maps on the source side. In a local field \(k((w))\) take positive
series \(T(w)=w^p t(w)\), \(V(w)=w^n v_0(w)=1/b(w)\), with
unit \(t,v_0\). Prepare \(T(w)+z=H_T(z,w)P_T\) and
\(V(w)+v=H_V(v,w)P_V\) in \(w\). Interchanging the two finite
determinant resultants gives, in characteristic two,
\[
 \frac{N_{V=v}(1+z/T)}{N_{T=z}(1+v/V)}
    =\frac{z^n}{v^p}J,\qquad
 J=\frac{H_V(v,0)^p}{H_T(z,0)^n}
       \frac{N_{V=v}(H_T(z,w)/t(w))}
            {N_{T=z}(H_V(v,w)/v_0(w))}.
\]
Indeed \(P_T(z,0)=z/H_T(z,0)\), and the same holds for \(P_V\).
Both restrictions of the unit \(J\) to the axes are
\(J_0=v_0(0)^p/t(0)^n\). Its normalized mixed coefficient is
\[
                 [zv]J/J_0=\Res_w T^{-1}\,db .
\]
To check this, the logarithmic \(z\)-derivative of \(H_T\) on the
axis is \([1/T]_{\ge0}\): differentiating the Weierstrass polynomial
and dividing by \(w^p\) gives precisely the negative-degree terms.
The coefficient of \(v\) in \(\Tr_{V=v}f(w)\) is
\(\Res_w f(w)dV/V^2\) by trace--residue transfer,
including zero differential and trace for an inseparable map.
The other derivative is symmetric. Thus with \(A=1/T,\ B=1/V\)
the mixed coefficient is
\(\Res(A_+\,dB+B_+\,dA)=\Res A\,dB\)
by integration by parts; positive-positive and negative-negative
terms have zero residue. Setting \(v=1/(zc(z))\) of order \(h-1\)
shows that this single mixed term gives the exact \(\mu_z\)-value
on \(J/J_0\), also at \(h=2\).

We apply this first with \(p=4,\ n=2d\) on \(L\), then square the
formula with \(p=2,\ n=d\) on \(E\) for the reference. If
\(u=u_0w^2+\cdots\), the leading coefficients change as
\(t_L(0)=t_E(0)u_0^2,\ v_{0,L}(0)=v_{0,E}(0)u_0^d\);
therefore their constants \(J_0\) cancel in the ratio.
The common factors \(b/z\) in \(Y=(b/z)(1+z/T)\) cancel too.
Consequently
\[
 P_z=J_{\rm rel}\,S/S_0^2,\quad
 S=N_{L/F}(1+\beta/c),\quad S_0=N_{E/F_0}(1+C/c_0),
 \qquad \mu_z(J_{\rm rel})=\psi_F(\Tr\beta).
\]
Here both \(S\) and \(S_0\) are viewed in \(k((z))\) via the
physical coordinates \(T=z,\ T_0=z\), respectively. The reference
mixed term is squared; the mixed residue is
\(\Res_L T^{-1}db=\Res_L\beta\,dT/T\).
Finally
\(\AS_Z(c(z))(P_z)=
\AS_L(\beta)(\beta+c)\): the squared reference makes
no contribution, and after trace transfer
\(c(z)d\log Y=dY+\beta\,d\log Y\). We use the first norm identity,
\(h\) even, and \(\AS_L(\beta)(\beta)=1\).
Equation \eqref{rev-even-eq-14-3} becomes
\begin{equation}
 \frac{\eps(W\mu)}{\eps(W_*\mu)}
 =\xi(\beta+c)^{-1}(\chi^2\omega_*)(C+c_0)
     \psi_F(\Tr\beta)\,\mu(S/S_0^2)^{-1}.            \label{rev-even-eq-14-4}
\end{equation}

The raw reference has the product of
the two odd rank-two formulas, with character product
\(\chi^2\omega_*\) at \(C+c_0\). For each tame Frobenius orbit
of length \(f\), use the known rank-two comparison over \(k_f\)
with its normalized single-block sign
\((-\delta_{d,k_f})^{\max(m,2h)}\) on passing back to the raw
block. The residue sign satisfies \(\delta_{d,k_f}=\delta_{d,k}^f\).
The finite-extension induction constants in rank two equal one,
and the lifting sign of the rank-one scalar epsilon is squared.
The difference between the product of the orbit characters at
\(C+c_0\) and \(\omega_*(C+c_0)\) is
\((-1)^{\sum(f-1)v_E(C+c_0)}\). Since the total orbit rank is
two and \(v_E(C+c_0)\equiv\max(m,2h)\pmod2\), this cancels the
raw single-block signs exactly, also for a virtual \(P\).
The additive factor for \(C\) occurs to total rank two and is one.
Thus \eqref{rev-even-eq-14-4} gives the complete physical formulas
\[
 \eps(W\mu)=
 \begin{cases}
 \xi(\beta+c)^{-1}\psi_F(\Tr\beta)\,
                  \mu(N_{L/F}(\beta+c))^{-1},&2h<m,\\
 \xi(\beta+c)^{-1}\psi_F(\Tr\beta)\,
          \mu(N_{L/F}(\beta+c)/c^4)^{-1}\eps(\mu)^4,&2h>m .
 \end{cases}
\]

The first case uses the ordinary \(\beta+c\) GJ box at
\(\frP^{m+1}\): on \(\frP^m\) the second determinant
terms have \(F\)-depth at least \(\lceil m/2\rceil>h\), and the
trace is in the ordinary domain. Thus the smaller scalar changes the Heisenberg middle integral only through its linear trace contribution. The second case is the second formula of Lemma~\ref{rev-even-native-scalar}. This proves all even \emph{pure}
scalar Swans at the unitary centre, with spectral factor respectively
\(q^{2m(1/2-z)}\) and \(q^{4h(1/2-z)}\); unramified twists follow.

For a nontrivial tame unit part of \(\mu\), use its global Kummer
factor and extension by zero at \(X=0\). Its contribution to
the local Section~\ref{rev-odd-even-scalar} wild branch is exactly the same \(\mu_z\):
in the midpoint chart its argument relative to \(1/z\) is a
principal unit, on which Kummer is trivial. Its transform also
has one opposite tame Fourier block \(K_\nu\) of rank one at
\(b=\infty\), and is lisse on the finite \(b\)-line. The extra
\(X=0\) epsilon quotient in \eqref{rev-even-eq-14-1} is \(B/B_*\), the determinant
ratio of its unramified Fourier stalks (the scalar twist there
is nontrivial tame). The extra \(b=\infty\) quotient is
\(\eps(RK_\nu,db)/\eps(R_*K_\nu,db)=B/B_*\), by
\cite[Theorem~4.9]{DeligneHenniart} on \(E\) applied to
\(\chi\) with \(\rho-P\) and the pulled-back tame line minus
one, since \(r/2+0<m\). Thus these new
factors cancel on opposite sides; their unramified Gauss parts
cancel because the two conductors and ranks agree. In all the
norm formulas the scalar \(\mu\) is retained, and
\(J_{\rm rel}\) is a principal unit. This gives the same result
for the arbitrary tame part.

\end{proof}

\begin{proposition}[Scalar tests of intermediate odd Swan]
\label{rev-even-odd-scalar}
The comparison of scalar local factors also holds for every odd Swan between one and the stability threshold.
\end{proposition}
\begin{proof}
Let \(1<h<m\) be odd; all other odd scalar tests are already covered
by Swan one or by the boundary/deep theorem. The notation \(E,L,d=m-2,
\rho,P,\omega_*,B/B_*,\beta,C,\xi,\xi_D\) and formulas \eqref{rev-even-eq-14-1}, \eqref{rev-even-eq-14-3}, \eqref{rev-even-eq-14-4}
in the even-scalar computation are retained. Now put \(n=h-1\) (even),
\(Z=k((z))\), and
\[
    b=zc(z),\qquad \lambda_Z=\mu_z\AS(c(z)),
\]
where \(c(z)\) is the physical scalar ordinary Laurent representative.
The wild inverse transform \(H_\mu\) at \(b=\infty\) is exactly the
\emph{raw} odd Fourier block of rank \(n\), Swan \(h\), type field
\(Z/k((1/b))\), ordinary coefficient \(c(z)\) and label \(\lambda_Z\).
Indeed its defining rank-one input has tame degree \(h-n=1\),
coordinate \((1/b)c(z)=1/z\), and complete character
\(\lambda_Z\AS(c(z))=\mu_z\). This identity is a
definition in the local Fourier category and involves no LLC in
rank \(n\). Normalizing the raw block introduces the sign of \S\ref{rev-section-B19}
\(-\delta_{1,k}=-1\); it cancels against the reference in the
relative factors below. The stationary/global Fourier identity \eqref{rev-even-eq-14-1}
and the two formal-map norm lemmas apply regardless of the parity of
\(h\).

For the pullback to the tame field \(E/B\), put \(g=(n,d)\), \(n'=n/g\),
\(s'=hd/g\). Each component \(Z_i\) of \(Z\otimes_B E\) has degree
\(n'\) over the unramified extension \(E_i/E\) determined by its
residue field, and is tame of ramification index \(d/g\) over \(Z\).
Indeed the leading term of \(1/b\) in \(z\) has degree \(n\); divide
its unit off by the unique nearby odd \(d\)-th root. The resulting
Kummer equation splits into the standard common-degree residue
orbits. On restriction to \(E\), \(H_\mu\) is the sum of the
constant inductions of odd blocks with field \(Z_i/E_i\),
rank \(n'\), Swan \(s'\), coefficient \(c(z)\) and label
\(\lambda_Z\circ N_{Z_i/Z}\) up to an unramified sign.

Indeed apply \S\ref{rev-section-B19} to the old physical
coordinate \(t=1/b\), with rank \(n=h-1\), Swan \(h\),
and tame degree \(d\). The old Fourier input coordinate is
\(t c(z)=1/z\) and the inverse character \(\mu_z\) is ordinary
for \(c(z)\,d\log(1/z)\), since the characteristic is two.
Here \((h,n)=1\) and \(hd>n\). For \(d>1\) the \(g\) inverse
centres have pole order \(s'-n'\). The powers of their leading
coefficients computed there are distinct since \((h,g)=1\),
so their images exhaust the inverse rank \(hd-n\).
Put \(f_i=[k_i:k]\), where \(k_i\) is the residue field of
\(E_i\). For normalized blocks the sign on a uniformizer of
\(Z_i\) is \((-1)^{f_i-1}\delta_{d/g,k_i}\) by
\S\ref{rev-section-B19}, including the rescaling when \(d=1\).
For the raw block the old sign contributes another
\((-1)^{f_i}\), giving \(-\delta_{d/g,k_i}\) apart from the
positive weight.

Write \(Q=s'/n'=hd/(h-1)\). Restrict \(\rho,\chi,P\) to
\(E_i\). The induction constants cancel between equal ranks.
For \(r>1\) the same calculation with tame degree one leaves
\(\gamma\) unchanged and gives the norm pullback of \(\xi_0\)
times the unramified character of value \((-1)^{f_i-1}\).
We treat \(r=1\) directly below. Let
\[
 Y=\gamma+C+c(z),\quad Y_0=C+c(z),\qquad
 {\mathcal{A}}=LZ_i=L\otimes_{E_i} Z_i
\]
where the constant pullback of \(L\) is understood and \({\mathcal{A}}\)
is the full multiplication algebra, possibly a product or nonreduced.
Indeed \(Q\ne m\) since \(2h\ne m\), and \(-r/2>-m\).
Thus \(Y,Y_0\) have valuation \(-\max(m,Q)\) on every
geometric factor in the valuation of \(E_i\). Counting lengths
in the determinants gives
\[
 v_L(N_{\mathcal A/L}Y)=-2\max(n'm,s'),\qquad
 v_{Z_i}(N_{\mathcal A/Z_i}Y/Y_0^2)=0.
\]
Both signs therefore disappear from the field evaluations.
The desired logarithmic quotient is
\begin{equation}
 \xi_0(N_{{\mathcal{A}}/L}Y)^{-1}\,
 \omega_*(N_{Z_i/E_i}Y_0)\,
 \chi\left(N_{{\mathcal{A}}/E_i}Y/(N_{Z_i/E_i}Y_0)^2\right)^{-1}
 (\lambda_Z\circ N_{Z_i/Z})
       \left(N_{{\mathcal{A}}/Z_i}Y/Y_0^2\right)^{-1}.                 \label{rev-even-eq-15-5}
\end{equation}
The constants multiplying a normalized wild \(H_\mu\) disappear
against the equal tensor conductors. Indeed the two slopes \(Q,m\)
of \(H_\mu|_{E_i}\) and \(\rho\chi\) are distinct. To pass
to \(db\) one also multiplies by the determinant quotient
\(\delta(b)^{n'}\) over the component, with the residue norm;
these factors are one as in \eqref{rev-even-eq-14-2}.

If \(Q>m\), transfer the subordinate scalar \(\chi\) to the
\(n'\)-dimensional odd block, with new coefficient \(Y_0\) and
label \((\lambda_Z\circ N)(\chi\circ N)\). The Section~\ref{rev-odd-covariance} proof of
this representation identity applies in rank \(n'\): the
coordinate degree \(n'\) replaces four throughout, the linear
cutoff uses \(n'm<s'\), the exponent \(s'-n'\) is odd, and the
image-rank argument uses \(\gcd(n',s')=1\). The same chart
exponents \(s'/2\pm1/4\) suffice. Pair it with \(\rho\) by the
two-block calculation in the proof of Proposition~\ref{prop:two-fourier-pairing}, or with the tame \(P\) by
the standard factor squared and the tame determinant at
\(N Y_0\). The quotient is \eqref{rev-even-eq-15-5}. The two-block formula in this
usage comes from the proof of Proposition~\ref{prop:two-fourier-pairing}. Its determinant
and norm computations are written in symbolic ranks \(n_i\).
The hypotheses used for its cancellations are even \(n_i\)
(\(\Res dt_i/t_i=n_i=0\)), odd \(s_i,d_i=s_i-n_i>0\),
coprimality \((s_i,n_i)=1\), and distinct slopes. All hold here
if the quadratic minimum has \(r\ge3\). No identification in
rank \(n'>2\) with an automorphic representation is required.

For \(r=1\) the following direct calculation applies in both slope
orderings. The determinant of \(\rho\) is tame and it agrees with
\(\omega_*\) on constants and a uniformizer, hence on the entire
multiplicative group. The virtual representation \(\rho-P\) has
rank zero, trivial determinant and break at most \(1/2\). The
block \(H_\mu|_{E_i}\otimes\chi\) has break \(\max(m,Q)>1\).
Strict determinant stability gives quotient one. In \eqref{rev-even-eq-15-5} the
principal ratio for \(\xi_0\) has lower-field depth at least two
because \(\max(m,Q)-1/2>1/2\); its scalar restriction agrees with
\(\omega_*\). The other relative norm is
\(1+p/Y_0+N(\gamma)/Y_0^2\), with \(p=\Tr\gamma\)
integral and \(v_E N\gamma=-1\).
The combined ordinary exponent is the logarithmic trace residue of
\(p+N(\gamma)/Y_0\); the first term has even multiplicity \(n'\)
and the second has positive valuation. This gives exactly one
on the right of \eqref{rev-even-eq-15-5} as well.

If \(m>Q\), there is the essential adjacent inequality
\[
              0<m-Q=(2h-m)/(h-1)<1
\]
because \(h<m\) and \(m\) is odd. Remove the top digit from \(\chi\)
using a quadratic Artin--Schreier character \(\alpha\) of Swan
\(m\). The residue \(\eta=\chi/\alpha\) has Swan at most
\(m-1<Q\), so Section~\ref{rev-odd-covariance} transfers it onto the odd \(H_\mu\)-block.
The resulting coefficient is \(t=c(z)+C_\eta\) and its label
is multiplied by \(\eta\circ N\). If \(n'=2\), work before this transfer. The two minimal
quadratic Swans are \(r,s'\), and \(m>\max(r,s')/2\).
Apply Theorem~\ref{thm:local-ramified-quadratic-pairs}
and Lemma~\ref{lem:native-quadratic-high-scalar} with the entire
scalar \(\chi\) on the second block. After division by the square
of its standard factor the two arguments are \(N_{\mathcal A/L}Y\)
and \(N_{\mathcal A/Z_i}Y/Y_0^2\). The label on the latter includes
\(\chi\circ N_{Z_i/E_i}\). Dividing the tame reference by the same
square leaves \(\omega_*(N_{Z_i/E_i}Y_0)^{-1}\) by determinant
stability. This gives \eqref{rev-even-eq-15-5} even for equal
minimal slopes.
Suppose \(n'>2\). Then \(Q\ne r/2\), by coprimality and the
reduced denominators \(n'\) and two.
In the following quadratic calculation use the absolute-trace
character. Indeed if \(\Psi(x)=\Psi_{\rm abs}(\kappa x)\),
scale the two block coefficients and the scalar coefficients
by \(\kappa\), scaling their Fourier frequencies accordingly.
The quotient of the determinant multipliers in the change of
additive character is \(\delta(\kappa)^{n'}=1\). In
\eqref{rev-even-eq-15-5} the last two norm ratios are unchanged,
and the first two factors acquire
\(\delta(\kappa)^{-n'}=1\). Thus we can take \(C_\alpha\)
in these coordinates as in \eqref{eq:quadratic-as-coefficients},
choosing \(\alpha\) trivial on the uniformizer.
We apply the pure quadratic
top-twist argument \eqref{rev-odd-eq-as-coefficients}--\eqref{rev-odd-eq-as-phase} of Section~\ref{rev-odd-as-descent} to the two odd blocks
of ranks \(n',2\). Its single-block restriction chart needs only
\(n_i m>s_i\), \(d_i=s_i-n_i\) odd and \((s_i,n_i)=1\).
The trace/AS discrepancy is the sum of one-field differential
terms, which vanishes since each complementary rank is even.
The induction constant to the power \(2n'\) is one (\(4\mid 2n'\)),
and the additive transport uses the same even powers and determinants as in \eqref{rev-odd-eq-as-phase}. These are all the rank uses in that
quadratic-top calculation. The original and restricted pure pairs
are evaluated by the same two-block calculation. The case \(r=1\) was treated above.

For the reference \(P\), the same one-block AS2 restriction and
induction give
\(\eps(H'\alpha)^2=\lambda_{H'}(t+C_\alpha)^{-2}\).
Indeed before squaring, the quotient of the new and original
standard formulas has the extra character denominator at
\(1+t/C_\alpha\), by semilinear squaring just as in the first
paragraph of the endpoint transfer in Section~\ref{rev-odd-as-descent}. The additive and AS
terms are signs and disappear on squaring. The additive-character
transport multiplies by \(\lambda_{H'}(D_\alpha^2)\) in the
notation of AS1; since \(C_\alpha D_\alpha^2\in U^m\) and the
determinant has break \(<m\), this converts the argument into
\(t+C_\alpha\). Its unramified induction sign also disappears.
The remaining tame variation against \(P\) is the determinant
value \(\omega_*(N(t+C_\alpha))^{-1}\), by the two-perturbation
formula for the dominant \(\alpha\): \(Q+0<m\), and
\(N(t+C_\alpha)/C_\alpha^{n'}\) is principal. Dividing \eqref{rev-odd-eq-as-phase} by
these reference factors, restoring the transferred \(\eta\),
gives \eqref{rev-even-eq-15-5}. Since \(m\) is odd all extra \(\eps(\alpha)\)
and scalar uniformizer signs to the even total degree \(2n'\)
are one.

If \(C_\eta+C_\alpha\) differs from the selected
ordinary coefficient \(C\) by an element \(a\) of valuation
at least \(-\lfloor m/2\rfloor\), \eqref{rev-even-eq-15-5} is unaffected: the changes
\(a/Y\), \(a/Y_0\) have normalized depths strictly greater than
half the largest pole \(\max(m,Q)\). The products of the
ordinary characters of all factors on these norm increments
therefore reduce to the linear phase of
\(Y(a/Y)\), or \(Y_0(a/Y_0)\), with their respective field norms.
The higher characteristic coefficients in these norms have twice
that depth and vanish. The two traces are identical by the equality
of total rank \(2n'\), and in fact each is a trace of a scalar of
even multiplicity. Tame \(P\) is trivial on the increments.

Multiplying \eqref{rev-even-eq-15-5} over the components and by \eqref{rev-even-eq-14-1}'s \(B/B_*\) gives
exactly the first norm argument of \eqref{rev-even-eq-14-3}, except for the single
factor \(Q_0=\psi_E(\Tr\gamma)\) from \(B/B_*\);
here \(h-1\) is even, and no further trace sign occurs in \eqref{rev-even-eq-15-5}.
The formal-map norm identities used in \eqref{rev-even-eq-14-3}
remain valid for possibly inseparable \(b=zc(z)\), because every
norm is defined as a determinant. For the logarithmic symbols
take the reduced field components with their Artinian lengths as in
Lemma~\ref{lem:quadratic-scalar-as-descent}. Norm pullback of an
Artin--Schreier character is restriction also for a radicial
extension, by Frobenius. Thus on each component one may use
\(c(z)d\log Y=dY+\beta\,d\log Y\) before taking the traced residues.
The first norm is still
\(\beta\prod_{b=zc(z)}Y=b^h(\beta+c(T))/c_h\), as follows
from its monic equation; the corresponding reference identity
is unchanged. On evaluating the auxiliary AS term of \(\lambda_Z\),
the now odd \(b^h\) contributes exactly
\(\AS_L(\beta)(b)^h=Q_0\), cancelling the extra
factor from \eqref{rev-even-eq-14-1}. The reference square has trivial AS contribution.
All the remaining terms give exactly \eqref{rev-even-eq-14-4}. We evaluate the rank-two reference, the induction constants and the Godement--Jacquet integral as in the even-scalar case, now with arbitrary odd \(h\). If a nontrivial tame unit component is
present, the same extra opposite Kummer block cancels the
finite-axis stalk quotient in the proof of Proposition~\ref{rev-even-even-scalar}.

\end{proof}

\subsection{The quadratic test that determines the extension}
\label{rev-even-higher-quadratic}

Two quadratic tests have distinct roles. A test with the same leading coefficient fixes the ramified-uniformizer sign. The other tests, including the other field characters with the same leading coefficient, must then agree with this one choice of sign.

\subsubsection{The rank-two tensor and the aligned period}

\begin{lemma}[Reduction to a rank-two tensor on the inverse trait]
\label{rev-even-quadratic-fourier}
For each odd-Swan ramified quadratic test, Fourier inversion reduces the quartic tensor computation to local factors of the lower rank-two input. An aligned test detects the odd Swan of its minimal tensor component.
\end{lemma}
\begin{proof}
For the field and character of Proposition~\ref{rev-even-simple-character},
take the raw weight-normalized quartic Fourier block \(W_1\),
\(s_1=2m\), \(n_1=4\). Let \(W_2\) be the minimal quadratic
test of odd Swan \(s_2=n\), \(n_2=2\).
At \(n=1\) the break \(1/2<m/4\) permits strict determinant
stability against \(W_2-1-\det W_2\). The determinant is tame.
The one-block Fourier calculations of
Lemmas~\ref{rev-even-determinant-gj} and~\ref{rev-even-tame-and-first}
therefore give the central factor
\(\eps_E(\sigma,du/u)^2\det W_2(N_{L/F}\beta)^{-1}\),
of tensor Swan \(4m\), where \(\sigma\) is the rank-two input.
Assume henceforth \(n\ge3\). Put \(d_i=s_i-n_i\) (thus \(d_1=2(m-2)\)). Write \(R_i,D_i\) for the wild and opposite tame germs of the two input sheaves as in the proof of Proposition~\ref{prop:two-fourier-pairing}. On the quartic side use the extension constructed in Lemma~\ref{rev-even-determinant-gj}. The inverse \(R_1\) has rank \(2d\) and is the tame induction of the rank-two representation \(\sigma=\tau_0\chi\), with \(d=m-2\). The rank-two inverse \(R_2\) is the degree-\((n-2)\) tame induction of its character. Its positive-weight-normalized Fourier block is \(\nu_2 W_2\), where \(\nu_2\) is the unramified sign \(-\delta_2\) of Lemma~\ref{lem:even-rank-fourier-normalization}. Here the notation also writes \(\nu_2\) for its value on a uniformizer. Define
\[
 S=s_1s_2-s_1d_2-s_2d_1+\Sw(R_1\otimes R_2).
\]
Then \(S=\Sw(W_1\otimes W_2)\), including equal slopes. In fact the Fourier sheaves have generic and stalk ranks \(s_i\) on the affine output line. Their product has compact Euler characteristic \(s_1s_2-\Sw_\infty\); its tame--wild cross terms have Swans \(s_1d_2+s_2d_1\). Plancherel for the product, as in \eqref{rev-odd-eq-16-2}, gives the Euler characteristic \(-\Sw(R_1\otimes R_2)\) on the input torus. These identities are additive in the virtual inputs used here.

Put \(u_i=\det W_i(T)\), \(a_i=\det D_i(T)\), and \(M_{ij}=\eps_0(W_i\otimes D_j,dX)\) with \(X=1/T\). All quantities in the following formula are unitary phases at the central point:
\[
 \eps(W_1\otimes W_2,dT/T)
 =u_1^{\,2}u_2^{\,4}\nu_2^{-(S-8+d_1d_2)}
 \frac{a_1^{\,2d_2}a_2^{\,2d_1}\eps_0(R_1\otimes R_2,db)}
      {M_{12}M_{21}}.
\]
The product identity \eqref{rev-odd-eq-16-2} uses no distinct-slope assumption. The tame Gauss multipliers cancel because the original single wild and tame block exponents at \(dX\) are \(d_i,-d_i\). Only after forming the product does the normalization of the quadratic raw block contribute \(\nu_2^{S-8+d_1d_2}\).

The two wild representations have different ranks and are irreducible on inertia, so there are no invariants in their tensor even at equal slope. Scaling \(dX\) to \(dT/T\) gives the two displayed determinant terms. The spectral factor is \(q^{S(1/2-z)}\). The single factors \(M_{ij}\) are obtained one tame Frobenius orbit at a time by determinant stability as in the proof of Proposition~\ref{prop:two-fourier-pairing}, once the single tame scalar comparisons are made; no quartic--quadratic comparison occurs there. The factor on the input side is a product of rank-two constants. Indeed the tensor product of the two tame inducing fields is a product of local fields. On each, the corresponding tensor summand before induction is a restriction of \(\sigma\) times a rank-one character. The ordinary induction formula with the pulled-back differential gives the indicated constant, including its induction multiplier. This is an arithmetic reduction and does not identify the quartic Whittaker period for an independently chosen test.

In particular choose \(n=m\) and take \(R_2\) on the \emph{same} degree-\(d\) tame cover with the character \(\chi^{-1}\). Lemma~\ref{lem:quadratic-fourier-normalization} realizes its normalized rank-two block as the quadratic test: its original trait is \(T_0=b/C\), and its odd type has coefficient \(C\) and label \(\chi^{-1}\AS(C)\), with the signs as in characteristic two. To compute the tensor Swan one may extend constants to split the tame deck group. Over the tame cover the base changes of \(R_1,R_2\) each have \(d\) summands. On the \(d\) diagonal summands the scalar cancels and the rank-two Swan is \(r\). On each of the \(d(d-1)\) off-diagonal summands the two scalar characters have different top digits: \(u\mapsto\zeta u\) changes the top coefficient by \(\zeta^{-m}\ne1\) because \((d,m)=1\). The lower rank-two break \(r/2<m\) then gives Swan \(2m\). Divide by the tame index \(d\) to obtain \(\Sw(R_1\otimes R_2)=r+2m(d-1)\). Consequently \(S=2m+r\), an odd integer. An unramified quadratic twist of the source reverses this test root and preserves the determinant and the standard factor.

Write \(m=s/2\)
and use the backward coordinate \(u=s-t\) of Section~\ref{rev-section-A20}.
Under \(\iota:E\to K\), \(\gamma=T^{-(l+1)}x\) maps to
\(\beta_0\). The rank-two test obtained by Fourier transform of
the tame pushforward of \(\chi^{-1}\) has the original coefficient \(\gamma\) and field label \(\chi_E^{-1}\):
\(\chi^{-1}=(\iota_*\chi_E^{-1})\AS_\Psi(-\beta_0)\)
in characteristic two. This is the odd rank-two Fourier correspondence of Lemma~\ref{lem:quadratic-fourier-normalization}.
An unramified normalization has no effect on its endo-class.
Its contragredient has exactly the repeated approximant simple
character used by the quartic at \((\gamma,\chi_E)\).

For this minimal quadratic test of level \(m/2\),
\S\ref{sec:normal} gives
\[
 \Sw(\pi\times\tau)
   =4\bigl(m/2+\mathbb A(\Theta_\pi,\Theta_{\tau^\vee})\bigr).
\]
Here \(\mathbb A\) is the normalized truncation distance. For the present pair
the distance is \(u/4\). Indeed immediately above this truncation
the defining approximation of \(\beta\) is the repeated \(\gamma\)
with the transferred character \(\chi_E\); the correction of
degree \(-u\) is trivial on degree \(u+1\) and higher and the
recursive characters agree. Immediately below it the quartic
approximation has degree four, by \(k_0(\beta)=-u\), whereas
the test's approximation still has degree two; equality of
endo-classes at that truncation would preserve this degree.
The normalized jump is \(u/4\) because the common chain has
period four. One can take the truncations on strict sides of
the jump to avoid endpoint conventions.

Substitution gives
\[
                         \Sw(\pi\times\tau)=2m+u.
\] Its odd exponent
distinguishes the two remaining unramified signs. By itself it does
not assert that the ratio of the two central epsilon phases is a sign.
\end{proof}

\begin{proposition}[The automorphic period at the aligning quadratic coefficient]
\label{rev-even-aligned-period}
The Whittaker period of the aligned test has logarithmic conductor \(2m+r\), where \(r\) is the minimal Swan of the lower rank-two input. Its central value uses the field-unit character and the chosen uniformizer operator.
\end{proposition}
\begin{proof}
First compute phases with unitary data. Write
\(\pi=\pi_{\rm u}|\det|^{\alpha}\) and
\(\tau=\tau_{\rm u}|\det|^{\alpha'}\), with real \(\alpha,\alpha'\) and unitary supercuspidals. Such twists exist because the restriction to the compact group \(J^1\) is unitary and its field uniformizer is a scalar multiple of a unitary operator. The independently computed identity \(\det W=\xi|_{F^\times}=\omega_\pi\) in Lemma~\ref{rev-even-determinant-gj}, with the even-valued field action chosen there, makes the same positive unramified twist unitarize the constructed irreducible Fourier parameter \(W\); the rank-two correspondence gives the same assertion for the test. For either gamma or epsilon factors the product shift is \(z+\alpha+\alpha'\), and the dual-source shift is \(z-\alpha+\alpha'\). Unramified twists preserve the coefficients, compact groups and Heisenberg weight lines, and multiply the quartic and quadratic field characters by $|N_{D/F}(\cdot)|^{\alpha}$ and $|N_{E/F}(\cdot)|^{\alpha'}$, respectively. We restore these twists after the phase calculation.

We use \(s=2m\), \(m=2a-1\), \(t=2{j_{\rm d}}+1\), \(j=m-{j_{\rm d}}=(s-t+1)/2\),
\(d_B=\lceil j/2\rceil\), and the source basis
\((1,X,b_0,Xb_0)\). The aligned test has generator \(x\), coefficient
\(\gamma=T^{-a}x\), and field character \(\vartheta_\tau=\chi_E^{-1}\),
up to a known unramified normalization. Write \(P_2\) for the
radical in the basis \((1,x)\). On each block physical endomorphism
degree is twice its \(P_2\)-degree plus target-block offset minus
source-block offset, for offsets \(0,t\). In particular both
diagonal blocks have even physical degree.

Put \(H'= (1+P_E^j)(1+P^m)\), \(P_E^j=P^j\cap\End_E(D)\).
Choose the upper polarization on grade \(m\): its two
arrows lie in the upper cross-block, since \(m\) is odd.
The E-linear arrow in this upper half is exactly off-diagonal,
with unipotent determinant one and zero \(\gamma\)-trace.
So the simple character on the intersection is
\(\psi_F\tr(\beta({\varkappa}-I))\). Its Heisenberg
weight gives a unit vector \(v\) and a dual weight functional
pairing to one. In particular the following lower and upper
block unipotents have the global right ordinary eigenlaw:
\[
          n_-(L),\ L\in P_2^{a-{j_{\rm d}}};\qquad
          n_+(L),\ L\in P_2^{a+{j_{\rm d}}}.
\]
Their physical grades are respectively at least \(m+2\) and \(m\),
with the grade-$m$ term's last digit in the chosen upper polarization.
This statement still holds when \(a-{j_{\rm d}}\le0\), by the physical grades.

In a supported expression
\(n M_d h\), \(h\in H'\subset1+P^j\), a fixed last row or fixed
first vector forces \(d\in U_D^j\), by the ideal-image argument of
Section~\ref{rev-period-calc-4}. The backward filtered identification gives
\(M_{d-1}-L_{d-1}\in P^{j+t}\subset P^{m+1}\) for the transported
E-linear matrix; thus the field element is absorbed in \(H'\).
For an upper unipotent element of \(H'\), choose its initial
E-linear approximation modulo \(P^m\) and retain just its upper
E-block. The lower block vanishes modulo \(P^m\); the two diagonal
E-multipliers must be \(1\bmod P_2^a\), since an upper unipotent
in the basis \((1,x)\) has first column \((1,0)^t\) and the
diagonal block error has even physical degree at least \(m+1\).
The remaining upper correction belongs to \(1+P^m\) with the
prescribed upper weight. The E-linear upper unipotent has
determinant one over \(E\), so its character is also exactly
\(\psi_\beta\). This proves that the matrix coefficient with
this weight functional extends on \(N_4J\) with the left
generic character \(\psi_a(n_{12}+Tn_{23}+n_{34})\).

If a supported matrix with either fixed datum has in addition
zero lower-left block, its \(H'\) factor has zero lower-left block.
Each diagonal block of that factor belongs to
\[
               \mathcal H=M_{U_E^{d_B}}(1+P_2^a).
\]
Indeed the diagonal of an E-linear element of \(1+P_E^j\) is
multiplication by a unit in \(U_E^{d_B}\). The diagonal correction
from \(P^m\) has even grade at least \(m+1=2a\), and the product
of its off-diagonal entry with the earliest E-linear error has
grade at least \(j+m\ge m+1\). The left upper factor contributes
only an upper unipotent in either diagonal block since the
lower-left one is zero. Thus the original quotient is supported
on \(N_2\mathcal H\), with every representative \(h=M_e k_2\),
\(e\in U_E^{d_B}\), \(k_2\in1+P_2^a\), admitted. On
\(\diag(M_e,I)\) the automorphic recursion gives
\(\chi_E(e)\), since the upper-left block of \(\beta-\gamma\)
vanishes. On \(\diag(k_2,I)\) the ordinary
trace is exactly that of the test. The test cancels both, giving
the positive quotient volume of \(\mathcal H\).

In the dual, use the first row of \(L\in P_2^{a-{j_{\rm d}}}\) and zero
second row in Lemma~\ref{rev-unr-column}. The right ordinary value is one by the
rank-one off-diagonal companion block. The row entries have depths
\(\lceil(a-{j_{\rm d}})/2\rceil,\lfloor(a-{j_{\rm d}})/2\rfloor+1\).
Thus the column lies exactly in the box of depths
\(\lfloor(a+{j_{\rm d}})/2\rfloor+1,\lceil(a+{j_{\rm d}})/2\rceil\); there its right
upper matrix has block in \(P_2^{a+{j_{\rm d}}}\) and its generic value
is one. Its self-dual measure is \(q^{-{j_{\rm d}}}\).
Set \(Y=b_0=g_x(X)/T\), \(B_\tau=\Phi_X(x)/T^2\),
\(R=M_Y\), \(C=M_{B_\tau}\). The norm identity gives
\(v_E(B_\tau)=t\), and \(C\) normalizes the test chain.
At zero column insert the vector \(v'=\Lambda(Y)^{-1}v\) and
the argument \(P_0(g)R=\diag(I,g C)U\).
The upper companion factor \(U=[I,J/T;0,V_0]\) fixes the
first basis vector and has weighted generic value one.

Its exact $E$-linear approximation is as follows. Write \(b_0^2=A+D_1 b_0\), \(A=A_0+A_1x\), and \(D_1=D_0+D'_1x\), using the $E$-linear decomposition fixed in \eqref{rev-unr-polynomial}. The four coefficients in the division of \(\Phi_X\) by
\(g_x\) are \(TD_0,TD'_1,T^2 A_0,T^2 A_1\), as follows from
\(g_x(X)=Tb_0\). Consequently \eqref{rev-unr-polynomial} gives
\[
 \frac JT-M_{D_1}=
  \begin{pmatrix}0&T(D'_1D_0+A_1)\\0&T(D'_1)^2\end{pmatrix}
     \in P_2^t,\qquad
 V_0-I=TD'_1 E_{12}\in P_2^{{j_{\rm d}}+1}.
\]
Here \(v_F(A_1)={j_{\rm d}}\), \(v_E(D_1)\ge {j_{\rm d}}+1\).
The E-linear \(\widetilde U=[I,M_{D_1};0,I]\)
has physical grade at least one off the identity, as does \(U\);
their difference has physical grade at least \(t\).
In particular \(V_0\) normalizes \(\mathcal H\) since its commutator
with \(M_e\), \(e\in U_E^{d_B}\), has \(P_2\)-degree at least
\({j_{\rm d}}+1+d_B\ge a\).

Put \(h=gC\). After removal of the left upper \(U\), the source
argument is \(q=U^{-1}\diag(I,h)U\), fixing the
first vector and with zero lower-left block. Its lower-right block
is \(V_0^{-1}hV_0\); the support argument and normalization of
\(\mathcal H\) just proved force \(h\in N_2\mathcal H\). Conversely
write \(h=M_e k_2\) as in the original, after the left quotient.
Set \(q_e=U^{-1}\diag(I,M_e)U\), and define
\(\widetilde q_e\) using \(\widetilde U\). Then
\(\widetilde q_e\in1+P_E^j\) and
\(q_e-\widetilde q_e\in P^{j+t}\).
Recursion, using \(2j+t-s=1\) for the discarded product, gives
the scalar
\[
 \chi_E(e)\,\psi_F\tr
       \{\beta(q_e-I)-\gamma(\widetilde q_e-I)\}=\chi_E(e).
\]
In fact the first trace equals the \(\gamma\)-trace of \(M_e-I\)
by \eqref{rev-unr-block-trace}; the second equals that same trace by E-linearity.
For the separate \(q_{k_2}\), physical grade is at least \(m+1\),
and its ordinary trace cancels the test by \eqref{rev-unr-block-trace}.
Both evaluations are scalar on the full Heisenberg space.
Thus the dual quotient sees just the same positive volume and the
one overlap \(\langle\Lambda(Y)^{-1}v,v\rangle\), multiplied by
the quadratic field value \(\vartheta_\tau(B_\tau)^{-1}\).
Writing \(\Lambda(Y)^2=c_Y I\), the overlap is nonzero and has magnitude \(q^{-1/2}|c_Y|^{-1/2}\): \(Y\) has odd valuation and carries the upper grade-\(m\) polarization to the transverse lower one.
Choose the full extension of the even-valuation scalar label by
\[
 \lambda_D(Y)=\sqrt q\,\langle\Lambda(Y)v,v\rangle.
\]
Lemma~\ref{rev-even-standard-uniformizer} shows that its square is \(c_Y\), and that the normalized inverse overlap is \(\lambda_D(Y)^{-1}\). The odd valuation therefore selects exactly one of the two extensions, also before unitary normalization. The central-power transports of Section~\ref{rev-period-calc-7}
now give the \emph{analytic central phase}
\[
           \lambda_D(g_\gamma(\beta))^{-1}
                         \vartheta_\tau(f_\beta(\gamma))^{-1}.
\]
All removed measures and absolute values are positive; no Gaussian phase was discarded. The spectral exponent is \(2m+r\): the critical-exponent calculations in Propositions~\ref{rev-even-quartic-field} and~\ref{rev-even-recover-input} identify \(u=s-t=r\). It is also visible from \(v_E(B_\tau)=t\) and the \(4m\) transport. Restoring the unramified twists by the stated spectral shifts and the norm pullbacks restores the full endpoint characters and their magnitudes. Thus the displayed phase gives the full central constant for the original data after this restoration.
\end{proof}

\subsubsection{The sign on a ramified uniformizer}

\begin{proposition}[The sign selected by the aligned test]
\label{rev-even-aligned-sign}
Exactly one extension at the ramified uniformizer gives the Fourier-side factor for the aligned quadratic test.
\end{proposition}
\begin{proof}
We use the unitary reduction and restoration of Proposition~\ref{rev-even-aligned-period}. Take the stationary field of Proposition~\ref{rev-even-quartic-field} with \(s=2m, d=m-2\), the inverse tame cover \(K=k((u))\) with
\(b=\ell u^{-d}\), and the quadratic field \(L/K\) of \(\tau_0\).
Its odd original level is \(r<2m\); put \(\beta=C+\gamma\),
\(T=b/\beta\), \(T_0=b/C\), \(F=k((T))\), \(F_0=k((T_0))\).
The raw quartic wild block has label
\(\xi=\xi_0(\chi\circ N_{L/K})\AS_L(\beta)\).
The normalized aligned test has quadratic label
\(\zeta=\chi^{-1}\AS_K(C)\).
Identify \(F,F_0\) by \(T\mapsto T_0\) for evaluating their original polynomials. Put
\[
 F_*=g_C(\beta),\qquad G_*=f_\beta(C),
 \quad g_C(Y)=N_{K/F_0}(Y+C),\quad f_\beta(Y)=N_{L/F}(Y+\beta).
\]
They are evaluated in \(L\) and \(K\), respectively. To evaluate the tensor from Lemma~\ref{rev-even-quadratic-fourier}, put
\(\delta_d=\sgn(\operatorname{Frob}\mid\mu_d)\). The
arithmetic phase is
\begin{equation}
 \eps(1/2,W_1\otimes W_2,dT/T)
       =-\delta_d\,\xi(F_*)^{-1}\zeta(G_*)^{-1}.                 \label{rev-even-eq-19-1}
\end{equation}
This holds for all the odd lower conductors \(1\le r<2m\), including purely inseparable
original fields. Its spectral factor for every \(r\) is the established
\(q^{(2m+r)(1/2-z)}\), and the established physical endpoint agrees
upon choosing \(\lambda_D=\xi\unr_L(-\delta_d)\)
in the overlap convention. In particular \(s=6,t=1\) has
\(m=3,d=1,r=5\) and requires the minus orientation.

\proofstep{1}{The tame and inverse factors}\hypertarget{proofstep:2468674}{}  Put \(z_b=1/b\), \(A=L\otimes_{k((z_b))}K\),
\(P=\beta\otimes1+1\otimes C\), and \(N_1=N_{A/L}, N_2=N_{A/K}\).
The two ordinary unit residues in the cross factors of the proof of Proposition~\ref{prop:two-fourier-pairing} are
\(c_1=\overline{T^{2m}N_{L/F}\beta}\) and
\(c_2=\overline{T_0^mN_{K/F_0}C}\). They satisfy \(c_1=c_2^2\)
because \(\beta/C,T/T_0\) are principal. More explicitly write in a
parameter \(v\) of either original field
\(t=v^n A_0(v), z_b=v^p B_0(v)\), with \((n,p)=(4,2d),(2,d)\).
Then \(c=A_0(0)^p/B_0(0)^n\), and substitution of
\(u=v^2U(v)\) cancels both copies of \(U(0)\).

In the Plancherel tensor formula used in Section~\ref{rev-section-A20} the raw quartic
normalization has \(a_1=e_1/u_1\) and the normalized quadratic
one has \(a_2=\delta_d e_2/u_2\), where \(e_i=\eps(W_i,dT/T)\)
and \(u_1=\xi(T),u_2=\zeta(T_0)\). The tame-orbit calculation in the proof of Proposition~\ref{prop:two-fourier-pairing}
uses the single tame scalar comparisons (Lemma~\ref{rev-even-tame-and-first} on the quartic,
Lemma~\ref{lem:fourier-tame-covariance} on the quadratic) and gives
\[
 M_{12}=(e_1/u_1)^d a_2^{2d}\zeta(c_1),\qquad
 M_{21}=(e_2/u_2)^{2d}a_1^d\xi(c_2).
\]
The cross normalization exponent \(S-8+2d^2\) is odd, since
\(S=2m+r\). Its sign is \(-\delta_d\). Thus the desired phase equals
\begin{equation}
 -\delta_d\,u_1^2u_2^4\,
       \eps_0(R_1\otimes R_2,db)/\xi_0(c_2).                 \label{rev-even-eq-19-2}
\end{equation}
Here \(\zeta(c_1)\xi(c_2)=\xi_0(c_2)\) since constants have zero
Artin--Schreier symbol and \(c_1=c_2^2\).

Mackey decomposition on the two degree-\(d\) covers gives
\begin{equation}
 \eps_0(R_1\otimes R_2,db)=
 \xi_0(b^d/N_1P)\,
 \chi\big(N_2P/N_{L/K}N_1P\big)\,
        \Psi\Res_L(\gamma\,db/b).                  \label{rev-even-eq-19-3}
\end{equation}
Indeed the compositum components of the two tame covers are indexed
by Frobenius orbits on \(\mu_d\); a component is the constant
extension \(K_f/K\), with the second embedding rotated by its root
of unity. The local induction multipliers are one for \(db\) as in
the proof of Lemma~\ref{lem:even-rank-fourier-normalization}, including the squared rank-two multiplier. The rank-two block on \(K_f\) has scalar twist \(\eta=\chi_{1,f}/\chi_{2,f}\)
given by the two pullbacks. On the diagonal \(P=\gamma\);
the orbit has size one. Off the diagonal \(\eta\) has odd Swan \(m\)
and ordinary coefficient \(C+C^\zeta\) because \((d,m)=1\);
\(P=\gamma+C+C^\zeta\) therefore has even valuation \(-2m\).

The scalar-dominant ordinary rank-two GJ formula of Section~\ref{rev-section-A20} and the
untwisted formula on the diagonal give
\[
 \xi_{0,f}(b/P)\,\eta(b^2/N_{L_f/K_f}P)\,
      \Psi_f\Res_{L_f}(\gamma\,db/b)
\]
on each component. The factors at \(b\) are the determinant
transport from \(db/b\) to \(db\). The unramified restriction sign in
the restricted field character is one at \(b/P\) off the diagonal,
of even valuation, and the diagonal uses no constant extension.
The two norm-lifted products of \(b^2\) cancel: both embeddings
have the same \(b\), and total degree \(d\). The additive factors
repeat \(d\) times, odd. The products of the remaining two field
arguments are the two norms in \eqref{rev-even-eq-19-3}.

\proofstep{2}{Resultants for a wild or inseparable coordinate}\hypertarget{proofstep:2471894}{}  In the above
general original parameter notation, take independent formal variables
\(t,z\); Weierstrass-prepare both coordinate functions
\[
 t(v)+t=U_t(v,t)P_t(v,t),\qquad z_b(v)+z=U_z(v,z)P_z(v,z),
\]
with monic polynomials of degrees \(n,p\). We use subscripts on norms
for the corresponding finite algebras. Interchanging their monic
resultants, in characteristic two without a sign, gives
\[
 \frac{N_z(1+t/t(v))}{N_t(1+z_b(v)/z)}
 =R(t,z)=U_z(0,z)^n
       \frac{N_z(U_t(v,t)/A_0(v))}{N_t(U_z(v,z))}.
\]
Indeed \(N_z v=z/U_z(0,z)\). All terms at right are formal units.
Since \(U_t(v,0)=A_0(v)\) and \(U_z(v,0)=B_0(v)\), one has
\(R(0,z)=1\), and
\[
  R(t,0)/N_t(1/(t z_b(v)))=t^{n+p}/c.
\]

For \(R(t,0)\), use \(N_t v=t/U_t(0,t)\) and evaluate the numerator
at the nilpotent fibre \(z=0\). Hence \(H(t,z)=R(t,z)/R(t,0)\)
lies in \(1+tz\,k[[t,z]]\). Evaluating this formula at the partner
trait, whose ordinary coefficient is \(1/(tz)\), gives the exact
two cross norms
\begin{equation}
 F_* = \frac{c_2 N_1P}{b^d T^2} H_2(T,z_b)^{-1},\qquad
 G_* = \frac{c_1 N_2P}{b^{2d} T_0^4} H_1(T_0,z_b)^{-1}.         \label{rev-even-eq-19-4}
\end{equation}
The algebra on the diagonal has no zero factor since its \(P\) has
the valuations just computed. All resultant manipulations retain
multiplicities. The unit \(H_2(T,z_b)\) lies at depth \(2m\) in
\(L\), where the field label \(\xi\) is ordinary. Its possible
leading exponent is a residue scalar times
\(\Res_L(\beta T z_b\,dT/T)=\Res_L dT/T=0\).
Likewise \(H_1(T_0,z_b)\) lies at depth \(m\) in \(K\), and the
test label kills its leading digit because
\(\Res_K dT_0/T_0=0\). These statements require
only that the two type degrees four and two are even.

Replace the arguments in \eqref{rev-even-eq-19-4} by their displayed prefactors within
these labels. The \(\xi_0\) argument in \(\xi(F_*)^{-1}\) is
\(b^d T^2/(c_2 N_1P)\). The combined \(\chi\) argument equals
\[
     \frac{N_2P}{N_{L/K}N_1P}\cdot
              \frac{(N_{L/K}T)^2}{T_0^4},
\]
using \(c_1=c_2^2\). The two Artin--Schreier exponents reduce to
\(\Res_L\beta\,db/b\), since the norm-symbol identity
gives
\[
 \Res_L\beta\,d\log N_1P+
 \Res_K C\,d\log N_2P
       =\sum_{A_h}\Res_{A_h} P\,d\log P=0.
\]
The residue with \(\beta\) equals the one with \(\gamma\), since
\(C\,db/b\) pulls back from \(K\) with even degree. Finally
\(u_1^2u_2^4=\xi_0(T)^2\chi((N_{L/K}T)^2/T_0^4)\).
Thus \eqref{rev-even-eq-19-2} and \eqref{rev-even-eq-19-3} give exactly \eqref{rev-even-eq-19-1}. Since
\(v_L N_1P=-r-2m(d-1)\), \eqref{rev-even-eq-19-4} gives
\(v_L F_*=-(2m+r)\), odd. Comparison with the preceding automorphic period identifies the sign for every odd defining defect \(t=2m-r\). Equivalently, in the stated Heisenberg matrix-coefficient convention the matching extension satisfies \(\lambda_D=\xi\,\unr_L(-\delta_d)\).
Undo the positive unramified twists. The resultant norm identity gives \(v_KG_*=v_LF_*=-(2m+r)\). Thus restoring the two endpoint characters multiplies their central product by \(q^{-(2m+r)(\alpha+\alpha')}\), exactly the product spectral shift above; the dual-source shift follows by replacing \(\alpha\) with \(-\alpha\). Formula~\eqref{rev-even-eq-19-1} therefore holds for the full central factor with the original field characters, and the sign prescription is unchanged.

For a fixed source type the overlap singles out its own field extension. The opposite source extension reverses the factor at this odd-Swan test. The sign prescription selects which member of the possible pair matches the given Fourier datum.

For a fixed embedded \(\beta\) and type this orientation is independent of the maximizing polynomial in the backward recovery of Section~\ref{rev-section-A20}. Indeed the difference between two \(b_0\)'s lies in the \(F\)-span of \(1,X\), whose nonzero elements have even valuation. Maximality gives valuation at least the odd integer \(t\) for the difference; it is therefore at least \(t+1\). The two associated graded bases are identical. They give the same upper Heisenberg line with its trace weight, and \(b'_0/b_0\in U_D^1\) acts by its fixed scalar. The sign prescription consequently defines the same character on the entire field.
\end{proof}

\section{Quadratic comparison and inversion at higher even Swan conductor}\runningguide{Part \thepart\quad\S\thesection\qquad Quadratic comparison and inversion at higher even Swan conductor}
\label{sec:higher-even-comparison}

The aligned period fixes the sign of the extension. The quadratic tests split into separated leading data, common leading residue, and scalar translates of ramified tests. Their factors determine the quartic representation; inversion additionally compares the lower representations obtained from different quartic coefficients and fields.

\subsection{Separated leading coefficients and unramified tests}

\subsubsection{The arithmetic resultants and the automorphic periods}

\begin{lemma}[Distinct breaks and the arithmetic resultants]
\label{rev-even-distinct-arithmetic}
When the leading coefficients separate, the arithmetic comparison is expressed by the two multiplication norms on the original fields, with their characters.
\end{lemma}
\begin{proof}
Take odd \(n\ge3\). The Swan-one test is evaluated separately
in the proof of Lemma~\ref{rev-even-distinct-native}. Use the
quadratic input field \(K_\tau\) with tame map of degree \(d'=n-2\), input character \(\theta_2\),
ordinary coefficient \(C_2\), test label
\(\zeta_2=\theta_2\AS(C_2)\) and parameter
\(T_2=b/C_2\). Retain \(K,L,C,\gamma,\beta,T,\xi\) for the source;
write \(X_1=\xi_0(\chi\circ N_{L/K})\). Form
\(A=L\otimes_{k((1/b))}K_\tau\), \(P=\beta+C_2\) with the two
embeddings understood, and let \(N_1,N_2\) be its norms to \(L,K_\tau\).
Set \(F_*=g_{C_2}(\beta), G_*=f_\beta(C_2)\).
For \(n\ne m\), or for \(n=m\) with distinct leading
residues, the exact arithmetic answer is
\begin{equation}
         \xi(F_*)^{-1}\zeta_2(G_*)^{-1},
       \qquad S=4\max(m,n).                                      \label{rev-even-eq-20-5}
\end{equation}
For \(n=m\) and \(r=2m-1\) the answer is
\begin{equation}
       (-\delta_d)^S\,\xi(F_*)^{-1}\zeta_2(G_*)^{-1}.              \label{rev-even-eq-20-6}
\end{equation}
For \(n=m\) and \(r=2m-1\), one has \(S=4m-1\) if a pair of tame sheets cancels
the top scalar digit, and \(S=4m\) otherwise.

To recognize a collision when \(n=m\), write the two maps
as \(b=\ell_i u_i^{-d}\) and the two scalar coefficients
\(C,C_2\) with leading terms \(c_i u_i^{-m}\). The normalized
squares \(T^m\beta^2,T_2^m C_2^2\) have residues
\(\ell_i^m c_i^{-d}\), since \(T^m\beta^2=b^m\beta^{-d}\)
and \(v_L(\gamma)>v_L(C)\). A sheet \(u_2=\rho u_1\)
cancels the top coefficient precisely when
\(\rho^d=\ell_2/\ell_1\) and \(\rho^m=c_2/c_1\). As
\((m,d)=1\), these equations have a common solution exactly
when the two residues agree, and then the solution is unique.

For \eqref{rev-even-eq-20-5} each component \(K'\) of \(K\otimes K_\tau\) over the common
tame trait has odd tame indices \(e_1=d'/(d,d'), e_2=d/(d,d')\)
over the respective inputs, besides a constant extension. The two
scalar pullback Swans \(m e_1,n e_2\) differ for \(n\ne m\).
For \(n=m\) with distinct residues both Swans are \(m\), and
the top coefficients differ on every component by the sheet
calculation. In both cases the maximum \(J\) is odd, and the
scalar product \(\eta\)
has ordinary coefficient \(D=C+C_2\) at this Swan, by norm
linearization on its strict upper half. Let \(L'=LK'\).
For \(r\ge3\), the odd rank-two Fourier pullback in Section~\ref{rev-section-B19}--Section~\ref{rev-section-B20}
gives the original field \(L'/K'\), coefficient \(\gamma\), and label \(\xi_0\circ N_{L'/L}\) up to an unramified sign.
The original level is \(r e_1<2J\). The rank-two scalar-leading formula used in Section~\ref{rev-section-A20}
GJ formula therefore gives the component at \(db\)
\[
 (\xi_0\circ N_{L'/L})(b/P)\,\eta(b^2/N_{L'/K'}P)\,
                 \Psi_{K'}\Res_{L'}(\gamma\,db/b).
\]
The putative sign disappears at the even valuations of \(b\) and
\(P\).

If \(r=1\), strict scalar stability gives the same expression
without identifying the restricted rank-two type: the inner break
is \(e_1/2\), and \(J\ge me_1>e_1\). Relative to \(db/b\),
stability gives \(\det(\tau_0|_{K'})(D)^{-1}\eps(\eta)^2\).
Put \(y=\gamma/D\), of \(L'\)-depth \(2J-e_1>J\). The pullback of
\(\xi_0\) kills \(1+y\): its original ordinary law kills
\(U_L^2\), hence its tame pullback has Swan at most \(e_1\).
Furthermore \(N(1+y)=1+\Tr y+Ny\), with
\(Ny\) of \(K'\)-depth \(2J-e_1>J\) and the trace in the strict
upper half. Thus \(\eta(N(1+y))=\psi_{K'}(\Tr\gamma)\).
The norm-pulled \(\xi_0\) at \(D\) is the restricted
determinant. The odd Tate formula for \(\eta\) and change to \(db\)
prove precisely the same component formula.

For \eqref{rev-even-eq-20-6}, both tame indices are one. A collision of the two leading
digits determines at most one tame-sheet isomorphism over the
algebraic closure, since \((d,m)=1\), and any such isomorphism
is Frobenius invariant by uniqueness. Its component is therefore
a rational diagonal, even when the two charts originally used
different constants in their tame equations. All other components
use the preceding scalar-leading GJ with \(J=m\).

On a collision
the scalar product has Swan \(\le m-1\), while \(P=D+\gamma\)
has odd valuation \(-r\). The matrix ordinary character
on \(1+P_2^m\) has coefficient \(P\): trace in an increment of
this depth has \(K\)-depth \(\ge(m+1)/2\), where both scalar
ordinary laws apply, and its determinant term has depth \(m\)
and is killed by the scalar product. Fourier support in that GJ
equation is \(P(1+P_2^m)\); the centred variable phases cancel
on the whole ordinary group. Its constant additive phase is
\(\psi_K(\Tr P)=\psi_K(\Tr\gamma)\).
At a rational component no unramified restriction sign occurs. The Frobenius-orbit arithmetic
therefore gives, in both cases,
\[
 \eps_0(R_1\otimes R_2,db)=
 X_1(b^{d'}/N_1P)\,\theta_2(b^{2d}/N_2P)\,
                             \Psi\Res_L\gamma\,db/b .
\]
The additive term repeats \(d'\) times, odd. Induction constants
are as in the proof of Lemma~\ref{lem:even-rank-fourier-normalization}. For distinct output slopes the Swan in
\eqref{rev-even-eq-20-5} is immediate. For \(n=m\) with distinct
residues, the \(d^2\) summands over the split tame cover each
have Swan \(2m\). Division by \(d\) gives input Swan \(2md\),
hence output Swan \(2m^2-4md+2md=4m\) by
Lemma~\ref{rev-even-quadratic-fourier}. For \eqref{rev-even-eq-20-6} one colliding diagonal replaces the covered
Swan \(2m\) by \(r=2m-1\).

The proof of \eqref{rev-even-eq-19-4} applies with \(d'\) on the quadratic side:
the two full-label prefactors for \(F_*, G_*\) are respectively
\(c_2N_1P/(b^{d'}T^2)\), \(c_1N_2P/(b^{2d}T_2^4)\).
No relationship between \(c_1,c_2\) is necessary because both
remain in the tame-orbit correction of the proof of Proposition~\ref{prop:two-fourier-pairing}
\(\zeta_2(c_1)\xi(c_2)\). For the same norm-differential reason
the residual Artin--Schreier exponent is \(\Res_L
\gamma\,db/b\). The only external sheet sign is
\((-\delta_{d'})^{S-8+2dd'}=(-\delta_{d'})^S\); this is one in
\eqref{rev-even-eq-20-5}. In \eqref{rev-even-eq-20-6} the same norm valuations give
\(v_L F_*=-S\), including the noncolliding case.
\end{proof}

\begin{lemma}[The automorphic periods outside a positive collision]
\label{rev-even-distinct-native}
The rank-two projection gives the same resultants for distinct original breaks, for unequal leading residue, and at defining defect one. This includes every minimal Swan-one test.
\end{lemma}
\begin{proof}
Write the source polynomials in the backward coordinates of Proposition~\ref{rev-even-recover-input}.
First take \(n=m\) and defining defect \(t=1\).
For the test generator \(Z=T^a\beta_\tau\), put
\(Q=(n_*+n_Z+(p_*+p_Z)X)/T\) and \(Y=g_Z(X)/T=b_0+Q\).
Here \(Q\) is a rational combination \(M+L X\) with integral
coefficients. Compared with \((1,X,b_0,Xb_0)\), the ordered basis
\((1,X,Y,XY)\) changes by the upper unipotent
\([I,M_{M+Lx};0,n(p_*+p_Z)]\). Since \(M+Lx\) is integral, this
preserves the auxiliary period-two chain with offsets zero and one
within each pair; the last triangular factor is an integral chain
unit. In particular the auxiliary congruence subgroup, the complete
ordinary eigenline for its trace against the \(\beta\), and
its Whittaker functional are the same intrinsic ones. Conjugation
preserves the generic character since the change is upper unipotent.
It preserves the first vector and last row and the block upper
parabolic. Thus the aligned \(t=1\) automorphic proof of Proposition~\ref{rev-even-aligned-period} still
restricts the source to \(N_4H_4\) wherever the first datum or last
datum is fixed and the lower-left block vanishes. This remains valid
when \(Y\) is a unit and the displayed basis does not split the
physical chain. Indeed \(j=m\) in Proposition~\ref{rev-even-aligned-period}, so
\(H'=1+P^m\). With zero lower-left block its two diagonal
increments have auxiliary degree at least \(\lceil m/2\rceil=a\),
and its upper block has degree at least \((m+1)/2=a\).
These are precisely the upper-block conditions in the auxiliary
group \(H_4=1+P_{\rm aux}^a\).

The row and column translations are therefore exactly the same.
Multiplication by \(Y\) gives the companion endpoint;
\(B=\Phi_X(Z)/T^2\) acts in the test field and normalizes its
chain, with \(v_{E_Z}B=v_LY\). At zero column \eqref{rev-unr-polynomial}--\eqref{rev-unr-block-trace} give the
upper companion, weighted generic value one, and cancellation of
the complete ordinary test phase. For the auxiliary chain bounds,
write \(\Phi_X=g_Z^2+(h_1X+h_0)g_Z+j_1X+j_0\).
Both \(h_0,h_1\) are divisible by \(T\), and \(j_0,j_1\) by
\(T^2\), just as at the aligned test: substituting
\(g_*=g_Z+(p_*+p_Z)X+(n_*+n_Z)\) preserves these bounds since both
added coefficients are in \(T\OO_F\) and the leading \(X^2\)
terms reduce by the integral monic \(g_Z\). Equivalently these follow
from the coefficient valuations of the quartic by
division by \(g_Z\). They ensure the upper companion of \eqref{rev-unr-polynomial}
is an integral auxiliary unit. The original and dual quotient
volumes therefore cancel. If \(Y\) has depth zero it belongs to
\(k^\times U_L^1\) and acts scalarly.

In the remaining case \(Y\)
has depth one and \(Y/b_0\in U_L^1\), since the positive-depth
combination \(Q=M+L X\) has depth at least two. Hence the phase of
its polarization overlap in either case is the same extension
\(\lambda_D(Y)^{-1}\) fixed by the aligned test. Restoring the central-frequency arguments gives
\(\lambda_D(F_*)^{-1}\vartheta_\tau(G_*)^{-1}\). Finally
\(F_*=T^{-m}Y\), so the outcome has
\(v_LY=4m-S\) by the norm valuation in Lemma~\ref{rev-even-distinct-arithmetic}, equation~\eqref{rev-even-eq-20-6}, and the fixed orientation
\(\lambda_D=\xi\unr_L(-\delta_d)\) yields \eqref{rev-even-eq-20-6} exactly.
Thus this orientation works simultaneously for \emph{all} tests at
the source break when the source defining defect is one.

For any defining defect \(t\)
Section~\ref{rev-period-calc-7}'s projected upper-test argument works for all odd \(n>m\).
It also works at \(n=m\) whenever \(Y=g_Z(X)/T\) is a unit. The
test is taken at its depth \(a_\tau=(n+1)/2\). Indeed start
with the Whittaker coefficient of Proposition~\ref{rev-even-aligned-period} normalized at one
with generic weights \(\psi_a(1,T,1)\) in the ordered \(b_0\)-basis; the upper Heisenberg choice is the one in the
aligned period proof. The upper-to-lower Gaussian decomposition
on \(1+P_{\rm aux}^a\) gives its exact pointwise value there,
\(\psi_F\tr(\beta({\varkappa}-I))\). For the lower factor
every matrix unit has physical degree at least \(2a=m+1\):
the excess offsets \((0,0,t,t)\) are nondecreasing. The upper
factor contributes the Whittaker value; this is a
character on the whole auxiliary subgroup since \(X\) raises the
auxiliary chain by one and \(2a+1>2a\). The assertion that $X$ raises the auxiliary chain by one
also follows from the characteristic coefficient bounds in
scaled powers and the integral auxiliary shear between type and power bases.

When \(n>m\) write \(\Delta=a_\tau-a\). The grouped source basis
in Section~\ref{rev-period-calc-7} is obtained from the type basis by \(S_0 D P\), where
\(S_0\) is the upper unipotent auxiliary unit to scaled powers,
\(D=\diag(1,T^\Delta,T^{2\Delta},T^{3\Delta})\),
and \(P\) is Section~\ref{rev-period-calc-7}'s integral upper shear for the chosen \(Z\).
Decompose \(P{\varkappa}P^{-1}\) for \({\varkappa}\in1+P_{\rm aux}^{a_\tau}\)
as upper times lower. The lower factor after conjugation by
\(D\) belongs to \(1+P_{\rm aux}^{a}\), and stays there
after conjugation by \(S_0\). We use the preceding pointwise
identity on it; no physical-chain invariance of \(S_0\) is
required.

The other factor stays upper throughout. The product
gives precisely the trace frequency of the scaled companion.
Projection to that probability character gives the global right law with value one. At \(n=m\) the same displayed identities hold with \(D=I\). In the specified cases \(Y\in k^\times U_L^1\) acts
scalarly on the type and commutes with the projected
frequency while preserving its auxiliary group. Hence its scalar phase is retained. All the row and column cuts, and the
nonzero original, now use only this global right law and the
\emph{test's} Whittaker support on \(N_2 E_\tau^\times(1+P_2^{a_\tau})\),
exactly as in Section~\ref{rev-period-calc-7}. Thus the automorphic quotient is the endpoint
\(\lambda_D(F_*)^{-1}\vartheta_\tau(G_*)^{-1}\). Both have the
computed arithmetic phase: in these ranges \(v_LF_*=-4\max(m,n)\)
is even. At \(n=m\) with no top collision the arithmetic norm
calculation for \eqref{rev-even-eq-20-6} uses only off-diagonal scalar-leading
components, so applies to arbitrary \(r\) as well.

The defect-one restriction for the analytic lower-test statement
can be removed by projecting the quadratic test also. For
\(n=2a_\tau-1<m=2a-1\), use Section~\ref{rev-period-calc-6}'s transported quadratic
test in the basis \((1,A)\), \(A=T^{a-a_\tau}Z\). Its verified
\emph{pointwise} value on \(H_2=1+P_2^a\) is the inverse ordinary
trace against \(M_A/T^a\), and its value at one is one. This
frequency is a character on \(H_2\) since \(M_A\) raises the
auxiliary quadratic chain by one. Probability-project onto that
right character; the value at one remains one. Before projection
the field element \(C_B=M_{B}\), \(B=\Phi_X(A)/T^2\), has the
right value \(\vartheta_\tau(B)\). The matrix \(C_B\)
is an auxiliary chain unit: \(\Phi_X\)'s degree-\(4-i\)
coefficient has valuation \(\ge\lceil i/2\rceil\), by the common
root valuation, so \(\Phi_X(M_A)\) raises the chain by four,
and \(N B=N Y\) is a unit for \(Y=g_A(X)/T\).
Thus \(C_B\) normalizes the subgroup and, since it commutes with
\(M_A\), its character. The field value survives the projector.

We use the preceding type-to-auxiliary projected quartic vector
(without source scaling); the upper shear to \((1,X,Y,XY)\) is an
auxiliary unit. Here \(Y\) has depth zero, since the scaled
quadratic norm divided by \(T\) has positive valuation whereas
\(X^2/T\) is a unit. It acts by the scalar matched field action
and preserves the projected right ordinary law because its integral polynomial and determinant preserve the ordinary subgroup and its character. Both source and
test thus have the required global right ordinary laws.

In the original quartic row cut of Section~\ref{rev-period-calc-7} (derived from the source)
the last row of \(g\) differs from \(e_2\) by an element of
\(e_2P_2^a\). Choose \({\varkappa}\in H_2\) with this same last row. Then
\(g{\varkappa}^{-1}\) is upper triangular with bottom row \((0,1)\), so
\(g=n\diag(b,1){\varkappa}'\). In the dual first-vector cut
\(g^{-1}e_1-C_B e_1\in P_2^a e_1\). Since \(C_B\) is an
auxiliary chain unit, \(h=g C_B\) has
\(h^{-1} e_1-e_1\in P_2^a e_1\); choose \({\varkappa}^{-1}\in H_2\)
with that first column. This gives
\(h=n\diag(1,b){\varkappa}'\). The quadratic right eigenlaw
removes the remaining scalar \(b\) in either case. Indeed
\(n(y)\in H_2\) for every
\(y\in T^{\lceil(a+1)/2\rceil}\OO_F\), with right character
\(\psi_a(-y)\) since \((M_A)_{21}=1\). Conjugating on either
diagonal and applying the left character forces
\(b-1\), respectively \(b^{-1}-1\), into
\(T^{\lceil a/2\rceil}\OO_F\) whenever its Whittaker
value is nonzero. Thus the diagonal itself is in \(H_2\).
The only quotient supports are exactly \(N_2 H_2\) at one and
\(N_2H_2 C_B^{-1}\) on the dual, where complete ordinary trace
cancellation \eqref{rev-unr-block-trace} gives the positive equal volumes. The auxiliary
column again has self-dual volume one. This proves the complete
endpoint with the labels for \emph{every} odd lower \(n\) and
every defining defect. Together with \eqref{rev-even-eq-20-5} every distinct odd
\(n\ge3\) now compares.

Section~\ref{rev-section-A12} supplies the pure type presentation \(Z^2=z_0T\) for each Swan-one orbit, with its
tame and unramified twists retained. Its field label is trivial
on all principal units: the ordinary subgroup begins at depth one
and the purely inseparable multiplication has zero field trace;
the additional twists are tame. Thus
\[
 g_{\beta_\tau}(\beta)/\beta^2
       =1+z_0/(T\beta^2)\in U_L^{4m-4},\qquad
 f_\beta(\beta_\tau)/N_{L/F}\beta\in U_{E_\tau}^1 .
\]
The second assertion follows from the strictly smaller valuation
of every quartic conjugate than that of the test coefficient,
including multiplicities. Since \(m\ge3\), \(4m-4>2m\), and the
quartic field label kills the first principal increment
by its ordinary law. Hence the physical lower endpoint just proved
equals \(\xi(\beta)^{-2}\det\rho_\tau(N_{L/F}\beta)^{-1}\).
On the arithmetic side the break of the quartic is \(m/2>1\);
the rank-zero determinant-one perturbation
\(\rho_\tau-(1\oplus\det\rho_\tau)\) has break \(1/2<m/4\).
Strict determinant stability gives the product of quartic standard
and tame scalar factors. Lemmas~\ref{rev-even-determinant-gj} and~\ref{rev-even-tame-and-first}, with
the additive standard sign squared, give precisely the same value.
This completes all unequal minimal ramified quadratic breaks.
\end{proof}

\subsubsection{Variation of the field label and the unramified tests}

\begin{lemma}[Varying the field label at the aligned coefficient]
\label{rev-even-aligned-units}
Varying a lower field label below the ordinary cutoff preserves the aligned formula with the corresponding new character value.
\end{lemma}
\begin{proof}
For every
defining defect keep \(Z=x\) in Proposition~\ref{rev-even-aligned-period} but replace the aligned
test field label by \(\vartheta_\tau=\chi_E^{-1}\eta\), where \(\eta\)
is trivial on \(U_E^{d_B}\), \(j=(r+1)/2\),
\(d_B=\lceil j/2\rceil\). This still defines the same ordinary
quadratic test character. In the all-defect physical proof both
angular arguments are in \(U_E^{d_B}\); hence their values,
the projectors and volumes remain exactly the same. The new
label is evaluated on the second endpoint. In the arithmetic graph
transport \(\eta\) by \(\iota\), so \(C_2=C\) still works and the
diagonal input is now \(\tau_0\eta\). In its automorphic GJ box
\(1+P_{2,K}^j\), determinants belong to
\(U_K^{\lceil j/2\rceil}\) by the trace degree and quadratic
determinant estimate, hence \(\eta\) is trivial there. The
ordinary coefficient and dual box stay \(\gamma\) and
\(\gamma(1+P_{2,K}^j)\), so the complete diagonal change is
\(\eta(b^2/N_{L/K}\gamma)\). Every noncolliding component retains
the scalar-leading ordinary coefficient and carries its extra label. Therefore the same Mackey product and the two resultants give \eqref{rev-even-eq-19-1} with the new \(\zeta_2\), and the previously
fixed sign orientation matches these tests simultaneously.
\end{proof}

\begin{proposition}[All regular unramified quadratic tests]
\label{rev-even-unram-tests}
Let \(\eta\) be a regular character of the unramified quadratic extension.
The local factors of the projected quartic type and of its
constant-field restriction agree for every \(\eta\).
\end{proposition}
\begin{proof}
Take the quartic type of Proposition~\ref{rev-even-simple-character} in the basis \((1,X,b_0,Xb_0)\).
The physical weights are \((0,2,t,t+2)\) and the auxiliary
period-two weights are \((0,1,0,1)\). Put \(s=2m,\ m=2a-1,\
t=2{j_{\rm d}}+1\), \(C\) for the test coefficient, and
\(g_C(W)=N_{E_2/F}(W+C),\ f_\beta(W)=N_{D/F}(W+\beta)\).
For a regular inducing character \(\eta\) of the unramified quadratic extension with Swan \(h<a\), the automorphic factor is
\begin{equation}\label{rev-even-eq-26-1}
 \lambda_D(g_C(\beta))^{-1}\eta(f_\beta(C))^{-1}
                q^{4m(1/2-z)} .
\end{equation}
At \(h=0\) choose a primitive integral unit coefficient as in Section~\ref{rev-period-calc-4}.
The following derivation of the support also applies to lower
minimal ramified tests, with \(\lambda_2\) their label.

In the lower range, put \(A=T^a C\), \(Y=g_A(X)/T\), \(B=\Phi_X(A)/T^2\), with
\(\Phi_X\) the quartic characteristic polynomial. Write
\(Y=b_0+\Delta_0+\Delta_1X\), with
\(\Delta_0=(n_A+n_*)/T\), \(\Delta_1=(p_A+p_*)/T\).
Both are integral, and \(\overline{Y}=\overline{\Delta_0}\ne0\);
at the allowed equal-break endpoint this is the sum of the two
distinct norm digits. The norm resultant gives \(B\) a field unit.
The upper change to \((1,X,Y,XY)\) is
\[
 P=\begin{pmatrix}I&M_\Delta\\0&V\end{pmatrix},\quad
 M_\Delta=\begin{pmatrix}\Delta_0&n_*\Delta_1\\
 \Delta_1&\Delta_0+p_*\Delta_1\end{pmatrix},\qquad
 V=I+T\Delta_1 E_{12}.
\]
Both \(P,P^{-1}\) preserve the auxiliary chain. In this basis
\(S=M_X\) advances that chain by at least one step. This follows
in scaled powers from the subdiagonal \((1,T,1)\) and
\(v_F([W^{4-i}]\Phi_X)\ge\lceil i/2\rceil\), or directly
by quadratic division. Transport the type seed by conjugation
by \(P\), a normalization that preserves its value at 1.

For
\(U_{\rm aux}=1+P_{\rm aux}^a\) write \(P {\varkappa}P^{-1}=uL\) by upper-unipotent
times lower-triangular elimination inside \(U_{\rm aux}\). In the physical
chain every nonzero entry of \(L-I\) has degree at least \(2a\):
within diagonal blocks the degree is twice the auxiliary degree,
and on the lower cross-block it is that degree plus \(t\).
The lower value is consequently ordinary on the full
Heisenberg space. Adding its trace to the upper generic exponent
recovers \(\alpha({\varkappa})=\psi_a(\tr S({\varkappa}-I))\);
the product term has auxiliary degree \(2a+1\), of trace depth
\(a+1\). Probability projection to \((U_{\rm aux},\alpha)\) keeps value
one at 1 and gives the right character globally. The matrix
\(R=M_Y=(S^2+p_AS+n_AI)/T\) and its inverse preserve the chain
and commute with \(S\), so the field scalar \(\lambda_D(Y)\)
survives projection. Here integrality follows from
\(S^2\in P_{\rm aux}^2\), \(p_A,n_A\in T\OO_F\);
invertibility on each lattice follows from its unit determinant.

The lower-range support requires a separate argument since the
transported quadratic test need not have Whittaker support in this
chart. In the type basis of Proposition~\ref{rev-even-aligned-period} any supported upper-block matrix
fixing the last row or the first vector has both diagonal blocks
in \(N_2\mathcal H\), where
\(\mathcal H=M_{U_{E_*}^{\lceil(m-{j_{\rm d}})/2\rceil}}U_{\tau}\),
\(U_{\tau}=1+P_2^a\), and \(E_*\) is the approximant in
the basis \((1,x_*)\). In an original projector term remove the
ordinary lower factor \(L\) on the right. The remaining matrix is
\(P\diag(g,I)P^{-1}u\), fixing the last row and with
first diagonal block \(g u_1\) for upper unipotent \(u_1\in U_{\tau}\).
Thus \(g\in N_2\mathcal H\). The right eigenlaw on upper
cross-blocks \(n_+(L')\), \(L'\in P_2^a\), compared with their
left conjugates imposes
\[
             e_2^t g-e_2^t\in(T^{\lfloor a/2\rfloor},
                                      T^{\lceil a/2\rceil}).
\]
This is the second-row lattice of \(P_2^a\), stable on the right
by the chain-order units. After removing the left upper unipotent
and the right \(U_{\tau}\) factor, the second row
\((e_1',e_0+p_*e_1')\) of \(M_{e_0+e_1'x_*}\) forces
\(e_0+e_1'x_*\in U_{E_*}^a\). Hence the exact original domain
after the left quotient is \(U_{\tau}\). On it the projected
source has the ordinary value prescribed by \eqref{rev-even-eq-3-starstarstar}.

\noindent\proofstep{1}{The dual column and block decomposition}\hypertarget{proofstep:2499177}{}  The dual column pairing is exactly the Section~\ref{rev-period-calc-4} box
\(T^{\lfloor a/2\rfloor+1}\oplus T^{\lceil a/2\rceil}\),
of self-dual measure one. At zero column, use
\[
 P_0(g)R=\diag(I,h)U,\qquad h=g C_B,\quad
 C_B=M_B,\quad U=\begin{pmatrix}I&J/T\\0&V_0\end{pmatrix}.
\]
The quadratic division \eqref{rev-unr-polynomial} puts \(U\) in the upper auxiliary
chain-order group with weighted generic value one.
The determinant of \(C_B\) is a unit. It is a chain-order unit
since the coefficients of the remainder of \(\Phi_X\) modulo
\(g_A\) have depth at least two, and \(M_A\) is integral in
the auxiliary order. 

\noindent\proofstep{2}{Support in the quadratic quotient}\hypertarget{proofstep:2499879}{}  The lower-block eigenlaw imposes
\(g^{-1}e_1-C_Be_1\in\pp_{E_*}^a\) as a column lattice
in the auxiliary chart, hence \(h^{-1}e_1-e_1\in\pp_{E_*}^a\).
Again remove the ordinary \(L\) from each projector term after
inserting \(R\) on the right. The upper-block matrix
\(P(P_0(g)R)P^{-1}u\) fixes the first vector. Its bottom-right
block is \(V h V_0 V^{-1}u_2\), with \(u_2\in N_2\cap U_{\tau}\).
Remove \(V\) on the left. The upper unit \(W=V_0V^{-1}u_2\)
fixes \(e_1\) and preserves the chain; therefore \((hW)^{-1}e_1\)
obeys the same congruence. Yet \(hW\in N_2\mathcal H\) by
the block support. The first-column congruence puts its
field multiplier in \(U_{E_*}^a\). This gives
\(hW\in N_2 U_{\tau}\) and then \(h\in N_2 U_{\tau}\), since \(W\)
is upper and normalizes \(U_{\tau}\). 

Conversely at \(h\in U_{\tau}\),
\(U^{-1}\diag(I,h)U\in U_{\rm aux}\), and \eqref{rev-unr-block-trace} gives
exactly \(\tr(M_A(h-I))\). 

\noindent\proofstep{3}{The endpoint characters and measures}\hypertarget{proofstep:2500890}{}  In both boxes the opposite test values are those of Section~\ref{rev-period-calc-4},
Section~\ref{rev-period-calc-6} by \(Q=\diag(1,T^{a-b})\) for ramified
tests and \(Q=\diag(1,T^{a-h})\) for unramified
primitive-leading tests. The dual also contributes its field
value at \(B\), whose residue is scalar even for the unramified
test (it is the scalar reduction of the constant remainder over
\(T^2\), since \(v_{K}(A)\ge1\)). The ratio is
\[
  \lambda_D(Y)^{-1}\lambda_2(B)^{-1}.
\]
The quotient measures agree by right translation, the determinant
is a unit and the column measure is one. Native-to-\(\psi_F\)
transport \eqref{rev-unr-basis-transport}--\eqref{rev-unr-integral-transport} gives \eqref{rev-even-eq-26-1}, since
\(Y=T^{2a-1}g_C(\beta)\), \(B=T^{4a-2}f_\beta(C)\).

\noindent\proofstep{4}{Transfer of a scalar-leading test}\hypertarget{proofstep:2501759}{}  For scalar-leading lower unramified tests transfer
\(\eta=\eta_0(\mu\circ N_{K/F})\) to the source, after successive
scalar removal. Its coefficient becomes \(\beta+c_\mu\), its
approximant changes by the same scalar, and \(b_0,t\) are
unchanged. Its field action acquires \(\mu\circ N_D\);
the quadratic and higher determinant errors on \(1+P^{m+1}\)
have \(F\)-depth at least \(a>\Sw\mu\).
The resultant norm identity transfers precisely that field
character back to \(\eta\).

For all integral leading tests of depth \(h\ge a\), including
scalar-dominant ramified \(\tau=\tau_0\chi\) with
\(h=\Sw\chi\ge\max(a,b_0)\) where
\(2b_0-1=\Sw\tau_0\), the formula is
\begin{equation}
 \frac{\eps_F(z,\pi\times\tau,\psi_F)}
      {\eps_F(z,\tau,\psi_F)^4}
   =\lambda_D(g_C(\beta))^{-1}
       \lambda_2(f_\beta(C)/C^4)^{-1}.                      \label{rev-even-eq-26-2}
\end{equation}
Here \(\lambda_2=\eta\) in the unramified case, and in the ramified
case it is the \(\lambda_{\tau_0}(\chi\circ N_{E_2/F})\)
with \(C=\beta_{\tau_0}+c_\chi\). For \(A=T^{h-a}X\) use
the unscaled powers, with diagonal transport
\(D'=\diag(1,T^d,T^{2d+1},T^{3d+1})\),
\(d=h-a\). The additional upper unipotent change \(U'\) has
entries, in the same five positions, 
\[
 T^{2d}n_*,\quad T^dp_*,\quad T^{3d}p_*n_*,\quad
 T^{2d}(p_*^2+n_*),\quad T^d p_*.
\]
Thus \(U'\equiv I\pmod T\), even at \(h=a\).
Indeed the columns of the powers in the type basis form
\(D'U'\), by \(X^2=Tb_0+p_*X+n_*\).
Write \(A_{\rm pow}\) for the companion in these powers,
\(S=U'A_{\rm pow}(U')^{-1}\) and \(Q=U'P\), with \(P\)
the grouping matrix of Section~\ref{rev-period-calc-5}.
For \(z'\in\mathsf K_\ell,\ \ell=\lceil h/2\rceil\), factor
\(Qz'Q^{-1}=ul\) as in \eqref{rev-period-eq-5-3}.
The physical degrees of the scaled columns are
\(0,4d+2,8d+4+t,12d+6+t\), strictly increasing. Thus
\(D'l(D')^{-1}\) is ordinary since \(4\ell\ge2a=m+1\).
The first subdiagonal of \(S\) is one and the entries below it
vanish, so the upper character has exponent \(\tr(S(u-I))\)
for \(\psi_h\). Adding the lower exponent gives exactly
\[
 \tr\big(P^{-1}A_{\rm pow}P(z'-I)\big)
       -\tr\big(S(u-I)(l-I)\big).
\]
Indeed \(Q^{-1}SQ=P^{-1}A_{\rm pow}P\). Thus the full linear
term uses the original grouped companion. In particular
\eqref{rev-period-eq-5-2} still yields the test trace and
conjugation by \(P^{-1}g_Z(A_{\rm pow})P\) preserves the
projector trace. Only the second term and the product of
two increments in the first trace require reduction modulo
\(T\) of their coefficients. Their errors have depth
\(2\ell+1>h\), since \(S\equiv J_4\) and \(Q\equiv P\bmod T\).
This gives the same middle character as the nilpotent reference
also for even \(h\).

The column and determinant cuts and quotient measures of
Sections~\ref{rev-period-calc-5} and~\ref{rev-period-calc-8}
now apply with the unchanged grouped companion.
The field element \(g_Z(A)\) belongs to \(k^\times U_D^1\)
since \(Z\) is a unit and \(A\) has positive valuation.
Its principal part acts by the simple character of
Proposition~\ref{rev-even-simple-character}.
On the test, \(Z^{-1}\in\OO_F[Z]\) by its unit norm.
Thus \(\Phi_A(Y)\equiv Y^4\bmod T\) gives
\(Z^4/\Phi_A(Z)\in1+T\OO_F[Z]\). Its eigenvalue survives
by Lemma~\ref{lem:quadratic-companion-projector} even when
this order is nonmaximal. This proves \eqref{rev-even-eq-26-2}
with the complete test fourth power and both field values.

Let
\(K/F\) be the unramified quadratic extension and \(\eta\) a regular
character of \(K^\times\), with test \(\tau_\eta\) of parameter
\(\Ind_{K/F}\eta\). We use the stationary quartic type,
\(s=2m,m=2a-1\), and its original field \(L/F\) and label \(\xi\).
Set \(h=\Sw_K\eta\), choose its ordinary coefficient
\(C\in K\) with respect to \(\psi_K=\psi_F\circ\Tr_{K/F}\),
and put \(g_C(Y)=(Y+C)(Y+C^\sigma)\), \(f(Y)=N_{L/F}(Y+\beta)\).
The two factors at the centre are
\begin{equation}
 \begin{cases}
 \xi(g_C(\beta))^{-1}\eta(f(C))^{-1},&2h<m,\\
 \xi(g_C(\beta))^{-1}\eta(f(C)/C^4)^{-1}
                      \eps_F(\tau_\eta,\psi_F)^4,&2h>m .
 \end{cases}                                                       \label{rev-even-eq-27-u}
\end{equation}
The logarithmic spectral powers of \(q_F^{1/2-z}\) are respectively
\(4m,8h\). At \(h=0\) one can put \(C=0\) in \eqref{rev-even-eq-27-u}, yielding
\(\xi(\beta)^{-2}\eta(N_{L/F}\beta)^{-1}\).

Indeed exact arithmetic Fourier transformation, its weight normalization,
and wild stationary decomposition commute with constant extension. The
local input restriction is the tame induction of the scalar norm
pullback times the restriction of the original rank-two lower input;
the input fields and \(L_K=LK\) are fields because the extensions are totally ramified. The shifted Fourier transform
restricts with its original Frobenius squared, and the positive
weight factor is \((q_F^{1/2})^2=q_K^{1/2}\). The raw quartic block
has no residue-field-dependent Fourier sign.

For the lower rank-two
type, Theorem~\ref{thm:quadratic-unramified-unit-lift} gives the original norm-pulled field
label times the unramified sign on its field. Since the AS symbol
pulls back by the norm, the resulting quartic label over \(K\)
is \((\xi\circ N_{L_K/L})\unr_{L_K}(-1)\) and the
ordinary coefficients are the original ones for the trace additive
character. The sign disappears at \(\beta+C\), of valuation
\(-2m\) or \(-4h\), respectively. The additive factor is one
since \(\Tr_{K/F}\Tr_{L_K/K}\beta=0\).
We now apply the established Section~\ref{rev-section-A20} scalar comparison over \(K\):
\(N_{L_K/L}(\beta+C)=g_C(\beta)\) and
\(N_{L_K/K}(\beta+C)=f(C)\). The projection formula for ordinary
Weil induction has multiplier \(\lambda(K/F,\psi_F)^4=1\);
the same fourth power identifies \(\eps_K(\eta)^4\) with the
displayed quadratic reference. This proves \eqref{rev-even-eq-27-u} on the Weil side
for every Swan for which the scalar result over \(K\) has been
proved. It makes no assertion about rank-four automorphic lifting.

The automorphic periods \eqref{rev-even-eq-26-1} and
\eqref{rev-even-eq-26-2} give the two lines of \eqref{rev-even-eq-27-u}, including positive-Swan tests with scalar leading
residue after successive norm removal. In the projected chart
take \(C\) by recombining the removed coefficients with the
ordinary coefficient of the remaining primitive test (an integral
generator for a tame remainder). This generates \(K\) and is
ordinary for \(\eta\), since the cutoff for \(h\) is at least
that of every summand.

We check that \eqref{rev-even-eq-27-u} is independent of this
choice, even at the middle digit. For \(h>0\) replace \(C\) by
\(C+c'\), \(v_K(c')\ge-\lfloor h/2\rfloor\). Put
\(Y=\beta+C,\ y=c'/Y\) in \(L_K\), using \(v(T)=1\).
Then \(v(y)\ge\max(m/2,h)-\lfloor h/2\rfloor>m/4\).
The relative change of the source argument is
\(N_{L_K/L}(1+y)\). Its quadratic term is beyond the ordinary
pairing with \(\beta\). For the test the change is
\(N_{L_K/K}(1+y)\), divided in the upper range by
\((1+c'/C)^4\), invisible to \(\eta\).
If \(v(y)>h/2\), only the trace in the quartic norm survives.
Equality requires \(h\) even and \(h>m/2\). Then
\(y\equiv c'/C\) modulo terms of valuation \(>h/2\).
Thus the trace still has depth \(>h/2\), and the second
coefficient has depth \(>h\), since both \(4\) and
\(\binom42\) vanish in the residue field. Consequently the
combined change has ordinary exponent
\(\Tr_{L_K/F}((\beta+C)y)=\Tr_{L_K/F}(c')=0\),
also for inseparable \(L/F\).

At \(h=0\), the type chart uses a
primitive integral \(C\). Its principal test-field terms are
tame-trivial and changing to \(C=0\) contributes a trace of an
integral constant with even quartic multiplicity on the source.
Consequently the same displayed value holds.

More generally a scalar transfer \(\mu\) of an unramified quadratic
test replaces \(\eta\) by \(\eta(\mu\circ N_{K/F})\), still regular.
Hence \eqref{rev-even-eq-27-u} already contains every such transfer in its final Swan
range. For a ramified minimal test of odd Swan \(n\), a scalar
twist with \(2\Sw(\mu)<n\) is still a minimal
odd-Swan test of the same break; the established minimal-test
comparisons apply whenever their leading/defining hypotheses hold.
This alone does not compare a scalar-dominant ramified
twist.
\end{proof}

\begin{lemma}[A scalar transfer below half the source Swan]
\label{rev-even-below-source}
A scalar transfer of a ramified test compares directly when both the scalar depth and the quadratic Swan lie strictly below the quartic break.
\end{lemma}
\begin{proof}
Write \(\tau=\tau_0\mu\) with \(\tau_0\) minimal ramified of odd Swan
\(n\), \(2h=2\Sw\mu<m\), and \(2n<m\).
Then the tensor comparison holds regardless of the parity of \(h\).
Put \(\pi'=\pi\mu,\ W'=W\mu\). Their logarithmic break is \(A=m/2\).
For the compact type the coefficient is
\(\beta'=\beta+c_\mu\); the approximating scalar shifts by the same
amount and the field label on even valuations is
\(\lambda'=\lambda_D(\mu\circ N_{D/F})\). Indeed the determinant's
quadratic and higher terms on the ordinary group have \(F\)-depth
at least \(a>h\); the scalar shift changes the power basis
by an integral upper shear and leaves its defining defect unchanged.
The lower-range support calculation in Proposition~\ref{rev-even-unram-tests} therefore applies to
\(\pi'\times\tau_0\). The reduction from \(\pi'\times\tau_0\) uses only tensor transfer in the Rankin--Selberg functional equation.

Write \(g(Z)=Z^2+pZ+n_0\) for the polynomial of the test
coefficient \(\gamma\), so \(v_F(n_0)=-n\), and put
\(\omega_0=\det\rho_{\tau_0}\). In all valued extensions use
\(v_F(T)=1\) temporarily. Every \(\gamma/\beta'\) has valuation
\(A-n/2>A/2\). Hence \(g(\beta')/\beta'^2\) is in the ordinary domain and its exponent is the trace of \(p+n_0/\beta'\).
The trace of \(p\) is zero in degree four and \(v_F(n_0/\beta')=A-n>0\).
The other relative endpoint \(f_{\beta'}(\gamma)/N_{D/F}\beta'\)
has \(E_\tau\)-depth at least \(m-n>n\), hence its original field
label is trivial there. Norms here use every conjugate including
its inseparable multiplicity. At the centre the period is
therefore
\[
          \lambda'(\beta')^{-2}\,
                        \omega_0(N_{D/F}\beta')^{-1}.
\]

On the Weil side \(\rho_{\tau_0}-(1\oplus\omega_0)\) has rank zero,
trivial determinant and break at most \(n/2<A/2\). Strict determinant
stability gives the product of the two scalar factors of \(W'\) at
\(1,\omega_0\), both of which already agree by the scalar theorem
applied to the original \(W\). The scalar GJ formula on
\(\pi'\) evaluates their product to the displayed value. In detail,
\(b=\Sw\omega_0\le\lfloor n/2\rfloor<A/2\); for an
ordinary coefficient \(c_0\) of \(\omega_0\), the increment
\(c_0/\beta'\) has valuation \(A-b>A/2\). Its source trace
is that of \(c_0\), which is zero, and its relative determinant
has depth \(A-b>b\). This leaves precisely
\(\omega_0(N\beta')^{-1}\). The two additive signs square to one.
Both logarithmic Swans are \(4m\); determinant agreement transports
the comparison to every additive character. This includes lower
scalar-dominant ramified tests with \(n<2h<m\) and \(2n<m\).
\end{proof}

\subsection{Matching leading residues at the same break}

\subsubsection{Ordinary characters and perturbations of a common coefficient}

\begin{lemma}[The ordinary character at a positive polynomial defect]
\label{rev-even-collision-ordinary}
For an equal-break pair whose leading residues agree, the projected automorphic period is an angular average on the quadratic field. The overlap within the relative ordinary cutoff gives the arithmetic expression with the same phase.
\end{lemma}
\begin{proof}
We use Section~\ref{rev-section-A20}, \(s=2m\), \(m=2a-1\), \(t=2j-1\), and write
\(x\) for its maximizing quadratic approximant with
\(X=T^a\beta\), \(b_0=g_x(X)/T\). The physical weights in the
type basis \((1,X,b_0,Xb_0)\) are \((0,2,t,t+2)\).
Let \(Z=T^a C\) be a minimal quadratic test generator of the same
break and leading norm digit. Write
\[
 w=p_x+p_Z,\quad M=n_x+n_Z,\quad Q=(M+w x)/T,\quad
 v=v_E(Q),\quad {j_{\rm d}}=a-v.
\]
Suppose \(1\le v<t/2\), \(2v\le j\). Let \(\chi_E\) be the recursive approximant character, \(\lambda_2\) the test field label
and \(G_{-,F}\) the Section~\ref{rev-period-calc-15} unit normalized angular sum for the rank-two inputs \((x,\chi_E),(Z,\lambda_2)\). The quartic phase, including its spectral power, is
\begin{equation}
 q^{(4m-2v)(1/2-z)} \lambda_D(g_C(\beta))^{-1}
               \lambda_2(f_\beta(C))^{-1}G_{-,F}^{\,2}.       \label{rev-even-eq-29-star}
\end{equation}
Only even valuations of the quartic field label occur. This is an
analytic assertion, with a rank-two expression for the angular
phase, before comparison with the independently constructed quartic
Fourier tensor parameter.

Take the shifted auxiliary chain of period two with weights
\((0,1,v,v+1)\). The multiplication identity on the four type basis vectors has the form
\[
 b_0^2=A_0+A_1X+(D_0+D_1X)b_0,\qquad
 v_E(A_0+A_1x)=t,\qquad v_E(D_0+D_1x)\ge j .
\]
These are the backward stratum's bounds. Put \(g'=TD_0,h'=TD_1\).
Then the two diagonal blocks of \(S=M_X\) are \(M_x,M_{x_2}\),
where \(p_2=p_x+h',n_2=n_x+g'\). Its cross blocks are \(T E_{12}\)
below and \(T M_{A_0+A_1x}E_{12}\) above, of respective shifted
degrees \(v+1\) and at least \(t+1-v\). Multiplication by \(b_0\)
raises the same shifted chain by at least \(v\). Indeed its first
two columns are the lower identity; the third follows from the displayed identity for \(b_0^2\); the fourth follows by multiplication by \(X\), which
raises the chain by one. Multiplication by \((M+wX)/T\) raises it
by \(v\), since the constant and linear terms each have this bound
by the two distinct residue degrees in the quadratic valuation
formula. Thus \(Y=g_Z(X)/T=b_0+(M+wX)/T\) raises the chain by
at least \(v\). Its physical valuation is \(2v<t\), so the inclusion
is equality after chain translation by \(v\), by the determinant.
The test multiplier \(B=\Phi_X(Z)/T^2\) translates its chain by
\(2v\) by the resultant norm identity. The transvection to the
grouped basis \((1,X,Y,XY)\) is
\[
 P=\begin{pmatrix}I&M_Q\\0&n(w)\end{pmatrix}.
\]
It and its inverse preserve the shifted chain; the off-block has
quadratic degree \(v\).

For the upper/lower elimination on \(H_4=1+(P')^a\) in the shifted
chain, lower triangular factors have physical degree at least
\(2a\), as the diagonal blocks have twice the auxiliary degree and
the lower cross-block gains \(t-2v\). Hence the ordinary
law there, combined with the left upper generic law, gives the
pointwise trace against the grouped companion as in Section~\ref{rev-period-calc-18};
the product term has shifted degree \(2a+1\). Project by the
probability character to get its global right law, preserving
the value one. The scalar \(\lambda_D(Y)\) survives since
it has even valuation and its matrix normalizes the shifted chain
and commutes with the companion. In \eqref{rev-unr-polynomial}
\[
 R=M_Y=\begin{pmatrix}0&M_B V_0\\I&J/T\end{pmatrix},\qquad
 U=P_0(M_B^{-1})R=\begin{pmatrix}I&J/T\\0&V_0\end{pmatrix}.
\]
Since \(R\) translates by \(v\), \(J/T\in P_2^v\), and \(U\)
preserves the shifted chain with upper generic value one. Section~\ref{rev-period-calc-15}'s
row and column tests now give exactly the cells of
\(U_{E_Z}^{j_{\rm d}}/U_{E_Z}^a\) on the original and translated by
\(M_B^{-1}\) on the dual; the source block cuts have exponents
\(a+v,a-v\), the quadratic type support is
\(N_2E_Z^\times(1+P_2^a)\), and the dual column has self-dual
volume \(q^{-v}\). The following evaluations give sufficiency.

Write \(q_Z=A+BZ\) on an angular cell, \(q_x=A+Bx\); in these
expressions \(B\) is the coefficient of the field representative.
Both diagonal formal embeddings of \(M_{q_x}\) are in the E-linear recursion box, since \({j_{\rm d}}\ge d_B=\lceil(2a-j)/2\rceil\)
by \(2v\le j\). In these type coordinates the approximant acts
on the two equal blocks by \(M_x\). By the character recursion of Proposition~\ref{rev-even-simple-character} the respective scalar values are
\[
 \chi_E(q_x)\psi_a\tr
       ((D_i-M_x)(M_{q_x}-I)),\qquad D_1=M_x,\quad D_2=M_{x_2}.
\]
They survive projection as in Section~\ref{rev-period-calc-18}. Both off-diagonal commutators
have shifted degree at least \({j_{\rm d}}+v+1=a+1\).
The lower diagonal error has degree at least \(j+1\), because
\(D_2-M_x\) has only a second column \((g',h')^t\).
This gives the same commutator bound on its diagonal.
The additional \(1+P_2^a\) factors have their complete ordinary
trace against \(D_i\). The conjugation by \(P\) now gives exactly
Section~\ref{rev-period-calc-15}'s \(F_+\) pointwise in the original, since its upper shear
is \(M_Q\) and its first diagonal block is \(M_x\).

For the dual, its complete upper phase and automorphic recursion
correction may be computed by Section~\ref{rev-period-calc-18}'s \emph{rational} two-by-two
identity. Its hypotheses follow from the characteristic polynomial
\[
 \Phi_X=g_x^2+(g'+h'W)g_x+T^2(A_0+A_1 W).
\]
In the division by \(g_Z\), direct expansion gives
\(a_{g,1}=h'\), \(a_{g,0}=g'+w^2+wh'\). Thus \(V_0=n(h')\)
and the 21-entry of the upper cross term after conjugation by
\(P\) gives, including the lower-left upper-unipotent removal
of \(V_0\), precisely
\[
 (w+h')+((w+h')A+(M+g')B)/N_{E_Z/F}(q_Z).
\]
Only the indicated two division coefficients enter that entry.

The remaining lower block is \(n(w+h')M_{q_Z}n(w+h')^{-1}\).
Its multiplier is \(M_{q_x}\) times ordinary error:
the companion difference for the test costs \(v+1\) and
\(v_F(B)\ge({j_{\rm d}}-1)/2\), while \(n(w+h')-I\) has degree at least
\(v\). Equivalently one may use \(q_{x_2}=A+Bx_2\) in the
dual upper and ordinary exponent and include the correction in \eqref{rev-period-local-18-3}, as follows by factoring \(M_{q_{x_2}}M_{q_x}^{-1}\in1+P_2^a\).
The rational perturbation identity \eqref{rev-period-local-18-4} now applies with
its parameter \(e=j\), since
\[
             2v_F(h')\ge j+1,\qquad 2v_F(g')\ge j+2,
             \qquad j+2{j_{\rm d}}\ge2a .
\]
Every term of the difference of exponents is therefore trivial in
\(\psi_a\), as in the proof of \eqref{rev-period-local-18-4}. The equal-rank rewriting
of the rational upper-plus-trace exponents has no additional
phase: its error numerator has the factor
\((1+A)B((w+h')A+(M+g')B)^2\), of valuation at least \(a+1\).
This proves pointwise equality with Section~\ref{rev-period-calc-15}'s \(F_-\), \emph{including}
the lower diagonal correction. In particular coefficient \(A_0,A_1\)
from the top block of the quartic relation has no
unaccounted contribution; the 21-entry and recursive trace just
computed do not use it.

The auxiliary equal-rank functional-equation argument in the proof of Proposition~\ref{rev-period-prop-15} and the inversion identity of Lemma~\ref{lem:quadratic-angular-inversion} give \(|G_{-,F}|=1\) and \(G_{+,F}=G_{-,F}^{-1}\), proving that the
direct integral is nonzero for the given labels. The equal
quotient volumes, column factor \(q^{-v}\), and
\(|\det M_B^{-1}|=q^{2v}\) give exactly the transported spectral
power. Including the two field multipliers and the central-frequency
transport yields \eqref{rev-even-eq-29-star}.

We use Section~\ref{rev-section-A20}, \(m=2a-1\), \(t=2m-r\), \(d=m-2\);
\(\beta=C+\gamma\), \(T=b/\beta\), \(T_0=b/C\).
Write \(C_2\) for the ordinary coefficient of a test of the
same Swan \(m\), with \(T_2=b/C_2\), scalar inverse input
\(\theta_2\) and test label \(\zeta_2=\theta_2 \AS(C_2)\).
Let \(\tau_*\) be the normalized odd quadratic block
of ordinary coefficient \(C\) and label
\(\zeta_*=\chi \AS(C)=\chi_E\), the approximant label of Proposition~\ref{rev-even-simple-character}.
For \(v=v_{E_*}(g_Z(x_*)/T)\) assume
\[
                   1\le v<t/2,\qquad 4v\le t+1.
\]
Then the arithmetic and physical phases agree and their factor is
\[
 q^{(4m-2v)(1/2-z)}\xi(g_{C_2}(\beta))^{-1}
       \zeta_2(f_\beta(C_2))^{-1}G_{-,F}^{2}.
\]
The two sign orientations of the quartic agree on the displayed
endpoint. The unit-normalized Section~\ref{rev-period-calc-15} sum \(G_{-,F}\) uses
the indicated pair \(\tau_*,\tau\).

Form \(A_0=K\otimes_B K_\tau\), where \(B=k((1/b))\) and \(K,K_\tau\)
are the two degree-\(d\) tame covers, and put \(A=L\otimes_K A_0\).
Write \(D=C+C_2\in A_0\), \(P=D+\gamma\in A\), with
\(n_1,n_2\) the two norms out of \(A_0\) and \(N_1,N_2\) the
norms out of \(A\) to \(L,K_\tau\). The two-map resultant of the
aligned calculation is valid before all locality comparisons:
\[
 g_{C_2}(C)=\frac{c_2 n_1D}{b^dT_0^2}\cdot
                  (1+O(T_0/b)).
\]
Its left side has \(K\)-valuation \(v-2m\) by the physical scaled
quadratic evaluation. On all but at most one tame sheet, \(D\)
has valuation \(-m\), since \((m,d)=1\). The displayed norm
forces precisely one colliding sheet, rational by uniqueness under
Frobenius, and there \(v_KD=-J\), \(J=m-v\). Since
\(v\le\lfloor m/2\rfloor\), \(J\ge a\). On \(U_K^a\) the scalar product \(\eta=\chi\theta_2\) has ordinary coefficient
\(D\), so its Swan is exactly \(J\), including \(J=a\).

Consider the ratio of the inverse local factors on that
sheet, \(\eps(\tau_0\eta)/\eps(\eta)^2\). Let \(D_*\)
be an ordinary coefficient of the complete \(\eta\) and
\(\Delta=D_*-D\) (signs agree in characteristic two). Agreement
on \(U_K^a\) gives \(v_K\Delta\ge1-a\), hence
\(v_K(\Delta/D)\ge {j_{\rm d}}=a-v\). Since \(2J>r\), the exact scalar-leading rank-two GJ formula used in Section~\ref{rev-section-A20}, at the logarithmic
differential, gives
\[
 \xi_0(\gamma+D_*)^{-1}
  \eta(N_{L/K}(\gamma+D_*)/D_*^2)^{-1}
                     \Psi\Res_L\gamma\,db/b .
\]
In particular the Tate middle factor, even or odd, has already
divided out against this \emph{reference}. This quotient has the
same value with \(D_*\) replaced by \(D\). Indeed \(P=\gamma+D\)
has \(L\)-valuation \(-2J\), and
\(v_L(\Delta/P)\ge2{j_{\rm d}}\ge(r+1)/2\), so that the source variation
is its ordinary character at \(\gamma\Delta/P\).
The relative argument of \(\eta\) is \(N(1+y)\) with
\(y=\gamma\Delta/[P(D+\Delta)]\), of \(L\)-depth at least
\(2{j_{\rm d}}+t-2v\ge m\). Thus \(Ny\) is killed by the Swan-\(J<m\)
character and \(\Tr y\) lies in \(\pp_K^a\), where
the coefficient is \(D\). The two exponents sum to the trace of
\[
       \gamma\Delta/P+Dy
           =\gamma\Delta^2/[P(D+\Delta)] ,
       \qquad v_L\ge 4{j_{\rm d}}-r=t+2-4v\ge1.
\]
Their phase is one. Only the displayed ideal and trace bounds are used, so the conclusion also holds for an inseparable quadratic field.

On every noncolliding sheet \(D\) is already an ordinary centre
of the scalar product of Swan \(m\). The same scalar-leading GJ
ratio applies there. Any unramified restriction sign from its constant extension
disappears on \(b/P\), of even valuation. Multiplying the sheet
ratios at \(db\) gives
\[
 \mathcal R=
 \frac{\eps_0(R_1R_2,db)}{\eps_0(R_*R_2,db)^2}
 =\xi_0(b^d/N_1P)\,
   \chi((n_1D)^2/N_{L/K}N_1P)\,
   \theta_2((n_2D)^2/N_2P)\,
                     \Psi\Res_L\gamma\,db/b .
\]
Here \(R_*=\Ind\chi\) is the rank-two reference
inverse. Its field determinant factors are retained at \(db\);
its two scalar sheets cancel their corresponding factors from the
numerator, leaving the displayed \(b^d\). Induction multipliers
are one for \(db\) by the proof of Lemma~\ref{lem:even-rank-fourier-normalization}. The Swan of the colliding
input on the side is \(2J\), so the Plancherel Euler identity used in Section~\ref{rev-section-A20} gives
\(S=4m-2v\), even. For the quadratic reference pair its
Swan is \(2m-v\) and its Euler factors are one by Proposition~\ref{prop:local-quadratic-aligned-coefficients}. Hence its
two normalization signs disappear on squaring, as does the quadratic sheet sign at even \(S\). The tame terms of the proof of Proposition~\ref{prop:two-fourier-pairing} on both sides
give exactly
\[
 \frac{\eps(W_1W_2)}{\eps(\tau_*W_2)^2}
       =\frac{u_1^2}{u_*^4\xi_0(c_2)}\,\mathcal R .
\]
Indeed \(c_1=c_*^2\) by the trait relation in Proposition~\ref{rev-even-aligned-period} and
\(\zeta_*(c_2)^2/\xi(c_2)=\xi_0(c_2)^{-1}\); \(u_1=\xi(T)\),
\(u_*=\zeta_*(T_0)\). The formula for the normalized quadratic
pair on its own may have a sign from either rank-two normalization,
whose square is one; all tame Gauss lines cancel as in \eqref{rev-odd-eq-16-2}.

Finally put \(F=g_{C_2}(\beta),F_0=g_{C_2}(C)\) and
\(G=f_\beta(C_2),G_0=f_C(C_2)\).
The four arguments equal, within their own labels,
\[
 F\doteq \frac{c_2N_1P}{b^dT^2},\quad
 F_0\doteq \frac{c_2n_1D}{b^dT_0^2},\quad
 G\doteq \frac{c_1N_2P}{b^{2d}T_2^4},\quad
 G_0\doteq \frac{c_*n_2D}{b^dT_2^2}.
\]
These follow from the same two-variable preparations, whose
endpoint mixed units are killed at their respective ordinary
cutoffs since both complementary degrees two or four are even.
As in the aligned proof the AS part of \(\xi(F)\zeta_2(G)\)
is \(\Psi\Res_L\gamma\,db/b\), and both squared
reference AS parts are one. Substituting the four arguments shows
\[
 \frac{u_1^2}{u_*^4\xi_0(c_2)}\mathcal R
     =\frac{\xi(F)^{-1}\zeta_2(G)^{-1}}
             {\zeta_*(F_0)^{-2}\zeta_2(G_0)^{-2}} .
\]
Restoring the two central powers in the equal-rank functional equation,
Lemma~\ref{lem:period-equal-rank-angular-cells} and
Proposition~\ref{prop:local-quadratic-aligned-coefficients} give, at the
logarithmic character,
\[
 \eps(\tau_*W_2)=\zeta_*(F_0)^{-1}\zeta_2(G_0)^{-1}G_{-,F}.
\] This proves the claimed phase; the scalar
on the positive even-valued physical source argument is the
prescribed \(\xi\).
\end{proof}

\begin{lemma}[The common quadratic coefficient and its perturbations]
\label{rev-even-collision-saturated}
At and beyond the ordinary cutoff each quadratic label admits
an upper translate with nonzero original integral. The arithmetic
factor for a positive collision reduces to a rank-two scalar
factor and its tame corrections.
\end{lemma}
\begin{proof}
We use the stationary quartic data, with
\(m=2a-1,\ t=2j-1\) the defining defect and \(u=2m-t\) the odd
derived level. For a test \((Z,\lambda_2)\) at the same Swan and
leading norm digit, suppose
\[
 Q=(n_x+n_Z+(p_x+p_Z)x)/T,\qquad v_E(Q)\ge j .
\]
This includes exact polynomial agreement. Write \(Y=g_Z(X)/T\)
and \(B=\Phi_X(Z)/T^2\). Then
\(Y-b_0=(n_x+n_Z+(p_x+p_Z)X)/T\) has physical quartic valuation
at least \(2j=t+1\). Thus \(v_D(Y)=t\), \(Y/b_0\in U_D^1\),
and the quadratic polynomial of \(Z\) is itself a maximizing
approximant for this same physical \(X\). The columns
\((1,X,Y,XY)\) give a graded basis with the same weights
\((0,2,t,t+2)\); their change from the old adapted basis
is upper unipotent and is the identity on the physical associated
graded. Indeed the shear has upper block \(M_Q\) of physical degree
at least \(2j-t\) and lower diagonal change \(n(p_x+p_Z)\)
of positive physical degree. In particular the physical upper
polarization of the grade \(m\) is the same.

We justify the use of this new approximant for the fixed simple
character. Write \(L/K\) for the quadratic type field on the
inverse trait, with input \(\chi\tau_0\). Keep \(b=T\beta\) and its
chosen tame root fixed. Apply just the Hensel construction in
Proposition~\ref{rev-even-recover-input} to the two maximizing
polynomials, obtaining scalar coefficients \(C,C'\) in \(K\).
Put \(i=(u+1)/2\), \(c=C'-C\). Since \(\beta-C\) and
\(\beta-C'\) both have odd \(L\)-valuation \(-u\), one has
\(v_K(c)\ge1-i\). Choose a character \(\alpha\) of \(K^\times\)
with coefficient \(c\) for \(db/b\) on \(U_K^{\lceil i/2\rceil}\).
Indeed \(2\lceil i/2\rceil\ge i\) makes this prescription
multiplicative. Extend first on the finite unit quotient and
then choose a value at a uniformizer.
Thus \(\Sw\alpha\le i-1\). Replace \((\chi,\tau_0)\) by
\((\chi\alpha^{-1},\tau_0\alpha)\), using \(C'\) and
\(\beta-C'\). These are valid coefficients since
\(a\ge\lceil i/2\rceil\) and the determinant of a degree-\(i\)
increment on the quadratic chain has depth at least \(i\).
The new determinant character on the approximant field
corresponds to \(\chi\alpha^{-1}\AS_K(C')\) by the second
Hensel identification.

Here is the equality of the two recursive restrictions.
For \(A\) of degree at least \(i\) in \(\End_K L\), the two
physical transports differ in grade \(i+t\ge m+1\) by the
filtered basis substitutions of Proposition~\ref{rev-even-recover-input}.
The resulting ordinary correction cancels the difference of
the two traces against \(\beta\), since \(2i+t-2m=1\).
Write \(z=\tr_K A\), \(e=\det_K(1+A)\). The remaining ratio is
\[
 (\alpha^{-1}\AS_K(c))(e)\,
     \Psi\Res_K z\,(c\,db/b+dc)=1 .
\]
Indeed the differential is the difference of
\(C'\,d\log(b/C')\) and \(C\,d\log(b/C)\).
Also \(v_K z\ge\lceil i/2\rceil\), \(e-1-z\in\pp_K^i\), so
\(\Res_K c\,d\log e=\Res_K z\,dc\) in characteristic two.
The principal field character is unchanged because the norm
twists cancel. Thus the same simple character admits the recursion
with \(E_Z\) acting by \(M_Z\) on the two blocks. On
\(U_{E_Z}^{d_B}\), \(d_B=\lceil(u+1)/4\rceil\), denote its
intrinsic determinant character by \(\chi_Z\). Its restriction
there is forced by the simple character on the first
diagonal block; no choice of extension below that depth affects
what follows. As in Section~\ref{rev-section-A20} it is ordinary with coefficient \(T^{-a}Z\)
on \(U_{E_Z}^a\). Put \(\eta=\chi_Z\lambda_2\) on
\(U_{E_Z}^{d_B}\). The Whittaker vector fixed in Section~\ref{rev-section-A20} in the test support is precisely the blocks \(g=M_e {\varkappa}\) after the left
quotient, \(e\in U_{E_Z}^{d_B}\), \({\varkappa}\in1+P_2^a\).
The lower off-block coefficient has zero first diagonal trace.
Thus the joint value on each of its cells is \(\eta(e)\).
The projected and recursive character calculation in the
dual aligned argument applies with the same chosen \(Z\), giving
exactly the same angular values; its other factors are the
transverse overlap at \(Y\) and the test value at
\(B\). In particular the unshifted denominator is nonzero precisely
if \(\eta|_{U_{E_Z}^{d_B}}=1\). In that case the phase is
\(\lambda_D(g_C(\beta))^{-1}\lambda_2(f_\beta(C))^{-1}\),
with logarithmic Swan \(2m+u\).
The overlap has the orientation fixed in Lemma~\ref{rev-even-standard-uniformizer}, since
\(Y/b_0\in U_D^1\) acts by its scalar.

For every remaining label one can instead arrange a nonzero
\emph{original} integral on this same field and type. Let \(h\) be
the last nontrivial unit depth of \(\eta\). It is intrinsic on
the subgroup in question and satisfies \(d_B\le h<a\);
the upper bound uses the two cancelling ordinary restrictions.
Write \([Z](A+BZ)=B\) for the coefficient functional on \(E_Z\)
and put \(\psi_0(x)=\psi_F([Z]x)\), of conductor ideal
\(\pp_{E_Z}^2\). For \(D'\in E_Z\) set
\(d'=T^{a-1}D'\) and right translate the Whittaker
seed by \(n_+(M_{d'})\), with the two-by-two upper block.
Moving this through \(\diag(g,I)\) to the left leaves
the original support exactly unchanged, multiplying the value by
\(\psi_a(T[gM_{d'}]_{21})\).

On \(g=M_e {\varkappa}\) and
\(v_{E_Z}(D')=1-h\), this value is \(\psi_0(eD')\): the error
\(T^{1-a}{\varkappa}(d')-D'\) has valuation at least \(1-h+a\ge2\).
Consequently the original integral equals a positive fixed quotient
volume times
\[
              \int_{U_{E_Z}^{d_B}}\eta(e)\psi_0(eD')\,d^\times e .
\]
There is always a nonzero value with \(v_{E_Z}(D')=1-h\).
Indeed substitute \(e=1+y\) and invert the finite additive
Fourier transform on
\(\pp_{E_Z}^{d_B}/\pp_{E_Z}^{h+1}\); the
multiplicative measure on these units is a constant multiple
of additive measure. All its frequencies must have valuation
at least \(1-h\). Higher valuations vanish by averaging
multiplicatively over \(U_{E_Z}^h/U_{E_Z}^{h+1}\), since this
is the last nontrivial digit of \(\eta\). Thus one of the indicated
translates has nonzero denominator, without a rank-four
comparison. The physical degree of its upper block is exactly
\[
                    2v_{E_Z}(d')-t=u-2h .
\]
Its dual period need not be the old overlap at \(Y\).

Indeed take \(m=5,u=3,t=7,a=3\) and the original maximizing
\(Z=x\). Take any character \(\mu\) of \(E\) of Swan
two; it is trivial on \(U_E^3\), so changing the test label
to \(\chi_E^{-1}\mu\) leaves its original ordinary coefficient
unchanged. In the arithmetic Fourier inverse, the unique
colliding diagonal rank-two summand is now \(\tau_0\mu\), where
the scalar break two exceeds the rank-two break \(3/2\). Its Swan
is four; on every off-diagonal component the leading scalars still
have distinct digits, of Swan five, hence their rank-two Swan
is ten. Thus the known GOS identity gives total tensor Swan
\(2m+4=14\), whereas the old aligned test has \(2m+3=13\).
In particular an unchanged positive-volume argument with only
the two old field endpoints cannot give the general factor.

We use the stationary quartic type and any minimal
test of Swan \(m\) as in the positive-collision proof. Let
\(v=v_{E_*}(g_Z(x_*)/T)>0\), possibly infinite. The two degree-\(d\)
tame inverse covers have a unique sheet on which the leading scalar
coefficients cancel. It is rational over the residue field; identify
\(K_\tau\) with \(K\) on just this sheet. Write
\[
 \kappa=\chi\,\theta_2^{\rm coll},\qquad
 h=\Sw_K\kappa<m,\qquad
 D=C+C_2^{\rm coll},\quad P=\gamma+D,\quad N=N_{L/K}.
\]
Here \(h=0\) includes tame and unramified characters. For finite
\(v>0\) one has \(v_KD=v-m\): the quadratic-to-quadratic resultant
from the positive-collision proof has left input valuation \(v-2m\)
and every other sheet has valuation \(-m\). If there is no nonzero
evaluation, the identical assertion means \(D=0\). The resultant-valuation calculation also proves that the cancelling sheet is unique: without such a sheet the quadratic evaluation has \(v=0\). If \(v<a\), then
\(h=m-v\) from the ordinary law on \(U_K^a\). If \(v\ge a\),
only \(h\le a-1\) is forced and the whole test character can affect
the answer. The element \(P\) never vanishes, because the two
summands have different valuation parity over \(L\).

With \(F=g_{C_2}(\beta), G=f_\beta(C_2)\), the complete arithmetic
factor is
\begin{equation}
 q^{S(1/2-z)}(-\delta_d)^S\xi(F)^{-1}\zeta_2(G)^{-1}\,
 \mathcal C,\qquad S=2m+\max(r,2h),                              \label{rev-even-eq-37-1}
\end{equation}
where for any ordinary coefficient \(c\) of \(\kappa\) on its
strict upper half, and \(c=0\) for \(h=0\), one has
\begin{equation}
 \mathcal C=\xi_0\!\left(\frac{P}{\gamma+c}\right)
  \kappa\!\left(N\frac{P}{\gamma+c}\right)
   \begin{cases}
     1,&2h<r,\\
     [\kappa(c)\eps_K(1/2,\kappa,db/b)]^2,&2h>r.
   \end{cases}                                                       \label{rev-even-eq-37-2}
\end{equation}
The two cases exhaust the possibilities by oddness of \(r\).
The squared scalar Gauss factor can be nontrivial at even \(h\).

Indeed all the noncolliding Mackey summands are scalar-leading of
odd scalar Swan \(m\), have the same full-character formula
as in the aligned proof with arguments \(\beta+C_2^{\zeta}\), and see
trivial unramified restriction sign at \(b/P_{\zeta}\) of even valuation. The only
other summand is the \(\tau_0\kappa\) over \(K\) itself.
Its Swan is \(\max(r,2h)\), by the two distinct breaks, so the
Section~\ref{rev-section-A20} Euler identity gives \eqref{rev-even-eq-37-1}'s Swan. For computing the phases
divide this diagonal summand by the explicit number
\[
          \xi_0(b/P)\,\kappa(b^2/NP)\,
                              \Psi\Res_L\gamma\,db/b .
\]
If this number is inserted in the sheet product, the resultant and
AS norm calculation of the aligned proof applies word for word,
with the independent labels \(\chi,\theta_2\); it uses no further
property of \(D\) or \(\kappa\) on the diagonal. The finite signs and
the tame terms hence give precisely
\((-\delta_d)^S\xi(F)^{-1}\zeta_2(G)^{-1}\).
The original-to-inserted quotient is
\begin{equation}
   \xi_0(P/\gamma)\,\kappa(NP)
       \frac{\eps_K(1/2,\tau_0\kappa,db/b)}{\eps_K(1/2,\tau_0,db/b)} .                              \label{rev-even-eq-37-3}
\end{equation}
This retains the determinant transport at \(b\): both numerator
and denominator before the change to \(db/b\) contained
\(\xi_0(b)\kappa(b)^2\). Applying the ordinary odd rank-two low/high GJ formulas used in Section~\ref{rev-section-A20} to \eqref{rev-even-eq-37-3} gives exactly \eqref{rev-even-eq-37-2}, including
the strict upper ordinary coefficient and the scalar middle
factor.

In particular keep the identical original generator \(Z=x_*\) and
vary its field label to \(\vartheta_\tau=\chi_E^{-1}\eta\),
with \(\eta|_{U_E^a}=1\). On transporting \(\eta\) to \(K\),
\(D=0,\kappa=\eta\). The centre phase relative to the original
aligned test is
\[
 (-\delta_d)^{S-(2m+r)}\,\eta(N\gamma/G)\,
    \frac{\eps_K(1/2,\tau_0\eta,db/b)}{\eps_K(1/2,\tau_0,db/b)} .
\]
Equivalently multiply \(\eta(G)^{-1}\) by the sheet-sign ratio
and \eqref{rev-even-eq-37-2} with \(P=\gamma\). Explicitly each noncolliding component has
phase variation \(\eta_f^\zeta(b^2/NP_\zeta)\). The diagonal's
transport supplies its remaining \(b^2\), the determinant and tame
cross terms supply \(T_0^4/c_1\), and
\(G\doteq c_1N_2P/(b^{2d}T_0^4)\) then gives the displayed
\(\eta(N\gamma/G)\). Thus off-diagonal phases are included even
though their Swans do not vary. At \(m=5,r=3\) and
\(\Sw\eta=2\), the Swan is \(14\) instead of \(13\);
the absolute factor has \((-\delta_3)^{14}=1\) and correction
\(\xi_0(1+c/\gamma)^{-1}\eta(N(1+c/\gamma))^{-1}
[\eta(c)\eps_K(\eta)]^2\). This is a direct arithmetic phase,
not an assertion about a translated quartic Whittaker vector.
\end{proof}

\subsubsection{Changes of representative and the finite angular sums}

\begin{proposition}[Changing a representative of a common test coefficient]
\label{rev-even-ordinary-perturbation}
When the test polynomial agrees to the saturated precision, both possible residual scalar ranges give equality of the local factors for the original test character.
\end{proposition}
\begin{proof}
Take as \(x\) in the original source the given maximizing
test polynomial as in the preceding reduction. Thus the test has
the same companion \(M_x\), character \(\lambda\), and
group \(E^\times H_2\), \(H_2=1+P_2^a\). Write
\(s=2m,\ m=2a-1,\ t=2j-1,\ u=2m-t\), and
\(b=\lceil(u+1)/4\rceil\). Let \(\eta=\chi_E\lambda\) on
\(U_E^b\). Its restriction is independent of the extensions of the
recursive character used below this subgroup. If it is nontrivial,
let \(h\) be its Swan there, so \(b\le h<a\). The already evaluated
trivial case need not be changed. All original data of the quartic,
including \(X=T^a\beta\), remain fixed.

Take \(D\in E\) of valuation \(1-h\) and let
\[
 Q=Q_0+Q_1 x=T^{a-1}D,\qquad v=v_E(Q)=m-h\ge a .
\]
Modify the monic quadratic test polynomial by
\[
     g_{x'}(W)=g_x(W)+T(Q_0+Q_1W).
\]
Its new companion \(M_{x'}\) is still Eisenstein, and its
difference from \(M_x\) has degree \(v+1\ge a+1\) on the
quadratic chain. The test is the same representation. For
each nonzero \(q_x=A+Bx\) and \(q'=A+Bx'\) the \emph{relative}
multiplication matrix discrepancy has degree at least \(v\),
by the valuation formula for a quadratic uniformizer. Thus
\(E'^\times H_2=E^\times H_2\) in the common two-by-two coordinates,
and their ordinary characters agree on \(H_2\) by the trace
annihilator. As in Lemma~\ref{lem:period-common-ordinary-presentation}, let \(\lambda'\) be
the restriction of the original inducing character to the
new \(E'^\times\), not a coefficientwise identification of field
characters. In particular for \(q'\in U_{E'}^b\),
\begin{equation}
 \lambda'(q')=\lambda(q_x)\,
  \psi_a\big(-\tr(M_x(M_{q'}M_{q_x}^{-1}-I))\big).
                                                               \label{rev-even-eq-42-1}
\end{equation}
The sign is the one for the opposite test seed; in characteristic
two the two additive signs agree.

First suppose \(2h<u\), equivalently \(2v>t\). Then the
new polynomial is again maximizing and \(Y'=g_{x'}(X)/T\) is the
old \(b_0\) times a principal field unit. The upper transvection
to its grouped basis is
\(P=[I,M_Q;0,V]\), \(V=I+TQ_1E_{12}\). It acts trivially on the
physical associated graded. The earlier and new upper
Heisenberg weight lines are equal: the physical upper grade subgroup
and its prescribed ordinary weight coincide. The left generic
functional is also the same under the upper unipotent regrouping.
For \(q'\in U_{E'}^b\), compute the new recursive first-block value
using this same normalized type vector. Conjugating
\(\diag(M_{q'},I)\) by \(P\) gives the upper cross
block \((M_{q'}-I)M_Q V^{-1}\) and first diagonal \(M_{q'}\).
Removing the upper on the left and using the recursion of Proposition~\ref{rev-even-simple-character}
on \(M_{q_x}\) contributes
\[
 \chi_E(q_x)\psi_a\left(T[(M_{q'}-I)M_Q]_{21}
                +\tr(M_x(M_{q'}M_{q_x}^{-1}-I))
                                   \right).
\]

The same value equals \(\chi'_{E'}(q')\) since the new left diagonal coefficient is exactly \(M_{x'}\). Combining with \eqref{rev-even-eq-42-1} and
replacing \(M_{q'}\) by \(M_{q_x}\) in the upper exponent gives
\begin{equation}
        \chi'_{E'}(q')\lambda'(q')
              =\eta(q_x)\psi_0(D(q_x-1)),\qquad
                    \psi_0=\psi_F\circ[x].
                                                               \label{rev-even-eq-43-2}
\end{equation}
Indeed \(M_{q'}-M_{q_x}\) has quadratic degree at least \(b+v\),
and multiplication by \(Q\) adds \(v\ge a\), making its upper
phase trivial. Since \(2b\ge(u+1)/2>h\), the given
\(\eta(1+y)\) on \(\pp_E^b\) factors through the additive
quotient \(\pp_E^b/\pp_E^{h+1}\): the product
correction has depth \(2b>h\). Duality for the nondegenerate
residue character \(\psi_0\) of conductor ideal \(\pp_E^2\)
gives a \(D\) with \(v_E D=1-h\) which cancels this entire
character in \eqref{rev-even-eq-43-2}. The denominator of the perturbed automorphic integral is positive.
Thus the \emph{complete result} is the aligned endpoint, with
the two polynomials formed from the new \(C'=T^{-a}x'\), the
test label \(\lambda'\), the original quartic \(\lambda_D\),
and logarithmic Swan \(2m+u\). Its sign orientation agrees with
the original one since \(Y'/b_0\in U_D^1\).

Now suppose \(2h>u\), equivalently \(2v<t\); these two cases
exhaust the possibilities because \(u\) is odd. Although
\(v\ge a\), the \(Y'=g_{x'}(X)/T\) has even physical
valuation \(2v\), and \(B'=\Phi_X(x')/T^2\) has quadratic
valuation \(2v\). In the shifted auxiliary weights
\((0,1,v,v+1)\), the preceding positive-polynomial calculation
applies to the groups \(1+(P')^a\) without any positivity assumption
on the lower cross-block exponent \(a-v\). The whole group is
compact and its members factor by upper/lower elimination: reorder
the reductions by their chain weights or diagonally remove the
even weight offsets to see that the trailing principal determinants
are units. The lower has physical degree at least \(2a\),
with the lower cross excess \(t-2v>0\). The scalar on the
endpoint \(Y'\) therefore survives the complete projector. Its
matrix translates the auxiliary chain by \(v\). In particular
in \eqref{rev-unr-polynomial} \(J/T\in P_2^v\), and \(U=P_0(M_{B'}^{-1})M_{Y'}\)
is an upper chain unit of weighted generic value one.

Assume \(a-v\le0\). For a nonzero term of the
source projector in the original absorb the ordinary lower
factor, leaving \(P\diag(g,I)P^{-1}n\), with
\(n\) upper unipotent in the shifted group (in the type coordinates).
This matrix is upper-block and fixes the last row, and its top-left
block is \(g n_1\) with \(n_1\in H_2\). Thus the parabolic support bound of Proposition~\ref{rev-even-aligned-period} forces \(g\in N_2M_{U_E^b}H_2\). This
equals \(N_2M_{U_{E'}^b}H_2\) by the common test presentation;
no claim that the broad row congruence alone forces units is needed.
In the dual the first-row source translation in \(P_2^{a-v}\)
cuts the column to the last-column box of \(P_2^{a+v}\), with
self-dual volume \(q^{-v}\); on it the right ordinary value
is one.

At zero column put \(g'=gM_{B'}\). The test support
forces \(g'\in N_2E'^\times H_2\). A surviving projector
term, after inserting the field scalar on the right and
removing its lower ordinary factor, has the form
\(P\diag(I,g')UP^{-1}n\). This is upper-block and
fixes the first column. Its lower diagonal is
\(Vg'V_0 V^{-1}n_2\in N_2M_{U_E^b}H_2\). Remove \(V\) on the
left and use the inverse first column: each of \(V_0V^{-1}n_2\)
and its inverse fixes \(e_1\) and preserves \(\pp_E^b\).
Consequently \((g')^{-1}e_1\in e_1+\pp_E^b\).
On \(N_2 E'^\times H_2\) this is precisely the restriction
\(g'\in N_2 M_{U_{E'}^b}H_2\) since \(H_2\) acts identically
on \(e_1\) modulo \(\pp_E^a\), preserves
\(\pp_E^b\), and a nonunit field multiplier cannot have
unit inverse image of \(1\). The converse values are computed next.
Both quotients are the same cells \(U_{E'}^b/U_{E'}^a\), the dual
translated by \(M_{B'}^{-1}\); corresponding quotient cells have
identical Haar measure, as in Section~\ref{rev-period-calc-15}.

The two diagonal recursions apply on every cell, since each has depth \(b\). The positive-shell calculation of
the rational perturbation in \eqref{rev-period-local-18-4} applies with the
branch lower bound \(b\) in place of \(a-v\).
Specifically \(b+v\ge a\), \(j+2b\ge2a\),
\(v\le j-1\), and \(t+1-v\ge v+1\). These give all
the ordinary commutator estimates, the entrywise lower bounds in \eqref{rev-period-local-18-4}, and the invisible-error bound \(b+v+1\ge a+1\).
Hence the dual angular function is still
\(F_-(q')=F_+((q')^{-1})^{-1}\) pointwise. The proof of Lemma~\ref{lem:quadratic-angular-inversion} uses only the ordinary coefficient on
\(1+B^2 TQ/N(q')\in U_E^a\), which follows from \(b+v\ge a\).
The first block is the old \(M_x\), so \eqref{rev-even-eq-42-1}, the upper shear, and
the same entrywise estimate used in \eqref{rev-even-eq-43-2} give exactly
\[
            F_+(q')=\eta(q_x)\psi_0(D(q_x-1)).
\]
The coefficient lift \(q'\mapsto q_x\) is a bijection of the
indicated cells. In fact modulo \(\pp^a\) it is a group
isomorphism on principal units, since multiplication differs by
\(B_1B_2TQ\) at depth at least \(2b+v\ge a\).

Choose \(D\) so that the following nonzero Fourier coefficient occurs:
\[
  I_D=\int_{U_E^b}\eta(q)\psi_0(D(q-1))\,d^\times q .
\]
Existence follows by finite Fourier inversion and last-digit
orthogonality as in the preceding saturated calculation, and
automatically \(v_E(D)=1-h\). The original integral is a positive
multiple of \(I_D\), the dual angular sum is the conjugate by
inversion, and the determinant and column have
\( |\det M_{B'}^{-1}|=q^{2v}\) and volume \(q^{-v}\).
The unitarily normalized epsilon factor is therefore
\begin{equation*}
 q^{(4m-2v)(1/2-z)}\lambda_D(g_{C'}(\beta))^{-1}
         \lambda'(f_\beta(C'))^{-1}
                  \frac{\overline{I_D}}{I_D}.                 
\end{equation*}
All endpoints are the two field values. In particular,
the spectral Swan is \(2m+2h\). Here the square of the residual
Tate phase is retained, including at even \(h\). Starting from
the same representation, the local functional equation also proves
independence of the thus evaluated number under the available
choice of a nonzero Fourier coefficient \(D\); the individual
endpoint factors need not be independent.

Fix the source type of Proposition~\ref{rev-even-simple-character}. Start with its own maximizing
quadratic polynomial \(g(W)=W^2+p(T)W+n(T)\), test
\(Z=x_*\), and test label \(\chi_E^{-1}\eta\), where
\(\eta|_{U_E^a}=1\). Fix the old arithmetic source once and for all;
identify \(E\) with the inverse tame field \(K\) through Section~\ref{rev-section-A20}'s
\(\iota\). Write \(h=\Sw_E\eta\), \(m=2a-1\),
\(\ell=a-1\), \(r=2m-t\), \(j=(r+1)/2\), \(d_B=\lceil j/2\rceil\).
The tame case \(h=0\) is already the common-label result and
requires no move. For \(h>0\) write
\(b=T^{-\ell}Z\), \(C=b/T\), using the old pulled-back parameter
on \(K\).

Set \(A=T(n'(T)+Zp'(T))+\ell p(T)Z\). Its \(E\)-valuation is
two, because \(n'\) is a unit and \(pZ\) has valuation at least
three. With \(\psi_0(y)=\psi_F([Z]y)\) one has
\[
       \psi_0(Dy)=\Psi\Res_K
                  \left(c_{\rm eff} y\,db/b\right),\qquad
       c_{\rm eff}=ZD/A .
\]
For separable \(E/F\), the coefficient pairing is
\(\Tr_{E/F}(y/p)\) and implicit differentiation gives
\(dT/p=dZ/(n'+Zp')\). If \(p=0\), use \(n(T)=Z^2\) as
the radicial coordinate in the coefficient pairing: for
\(y=y_0(T)+Zy_1(T)\), the first term has zero residue against
\(dZ/(Tn')\), and the second has residue
\(\Res_F y_1\,dT/T\) by the coefficient-of-\(Z^{-1}\)
identity. Finally \(db/b=dZ/Z+\ell dT/T\); this is exactly the
stated factor \(A\), including its \(\ell pZ\)-term.

For any ordinary coefficient \(c\) of \(\eta\) for \(db/b\),
choose \(D\) so that \(ZD/A=c\). This is possible and gives
\(v_E D=1-h\). Put \(Q=T^{a-1}D=Q_0+Q_1 Z\), \(v=v_E Q=m-h\ge a\),
and use the changed original polynomial
\(g'(W)=g(W)+T(Q_0+Q_1W)\), with its changed field label
\(\lambda'\). Lemma~\ref{lem:period-common-ordinary-presentation}, comparing its
degree-\(a\) congruence subgroup and field with the original ones, says it gives the identical
rank-two representation. Its inverse tame sheaf is therefore
identical as well: Lemma~\ref{lem:quadratic-fourier-normalization} identifies both normalized blocks with that
same rank-two representation, their raw signs are identical, local
Fourier inversion identifies the induced inverse, and the shared
leading sheet identifies its rank-one character. This last
identification is unique since the other sheets have distinct leading
scalar digits. Thus the colliding character is still \(\eta\).

The \emph{new} arithmetic coefficient \(C_2'\) is computed at the fixed
\(b\) by \(T'=T(1+H)\), \(Z'=Z(1+H)^\ell\) and
\(g'(Z',T')=0\); the old \(T\) in these local equations is \(T_0\).
The constant error is \(TQ\), and the coefficient of \(H\) for the
old polynomial is \(A\). The coefficients \(Q_i\), under composition
with \(T'\), change by an increment of relative depth at least
\(v_E H\), separately on each monomial. The old terms of order at
least two in \(H\) have coefficients of depth at least two, even
for radicial \(g\). Hensel after division by \(T\) gives the
unique \(H\) of depth \(v\) and
\[
 H=TQ/A+O(\pp_E^{2v}),\qquad
 D_{\rm ar}=C+C_2'=CH/(1+H)
             =bQ/A+O(\pp_E^{m-2h})
             =c+O(\pp_E^{m-2h}).
\]
The final error has positive valuation. Hence \(D_{\rm ar}\) is
itself an ordinary coefficient and
\(\eta(D_{\rm ar})=\eta(c)\): their relative error has depth at least
\(m-h>h\). We apply the general collision formula \eqref{rev-even-eq-37-1}--\eqref{rev-even-eq-37-2} to this
new test presentation and the fixed old arithmetic source, choosing
\(c=D_{\rm ar}\) in that formula. Its normalized angular correction
is exactly 1 if \(2h<r\), and exactly
\([\eta(c)\eps_K(1/2,\eta,db/b)]^2\) if \(2h>r\).
There is no presumed change-of-data covariance on the quartic side.

On the low branch the re-centring merely requires the
restrictions to agree on \(U_E^{d_B}\). This follows since
\(d_B\ge \lfloor h/2\rfloor+1\) there, with the above choice
of \(c\). Equivalently, if a low-branch frequency was chosen only
to this precision, the same arithmetic result holds: for another
\(c\), \(\Delta=D_{\rm ar}-c\) has valuation \(\ge1-d_B\).
Then \(y=\Delta/(\gamma+c)\) has \(L\)-depth at least
\(r+2-2d_B\ge j\). Both \(\xi_0(1+y)\) and
\(\eta(N(1+y))\) are ordinary; the quadratic norm term has depth
at least \(j>h\), and the trace depth is at least \(d_B\).
Their product has exponent \(\Tr_{L/K}\Delta=0\).

For the high branch \(d_B\le\lceil h/2\rceil\). In the scalar
unit Tate integral at \(c\), translation by
\(U^{\lfloor h/2\rfloor+1}\) kills every coset outside
\(U^{\lceil h/2\rceil}\): the ordinary law at \(c\) leaves
the linear frequency \(c(q-1)\). Thus the automorphic integral
\(I_D=\int_{U^{d_B}}\eta(q)\psi_0(D(q-1))d^\times q\)
is nonzero. Its phase satisfies
\[
                  \operatorname{ph}(I_D)^{-2}
                      =[\eta(c)\eps_K(1/2,\eta,db/b)]^2 .
\]
Indeed additive characters are real, the conjugate Tate unit sum has
the inverse multiplicative character, and the constant factor at
\(q=1\) disappears on squaring. If one selected an arbitrary
nonzero \(I_D\), a centre rather than the identity could survive;
the specific choice of \(c\) above avoids any such ambiguity.

Finally the new endpoint \(Y'=g_{Z'}(X)/T\) has
\(v_LY'=\min(t,2v)\), including the high-branch shift
and the low-branch still-maximizing test. The terms have different
valuation parity. Hence
\[
 v_LF'=v_L(T^{-m}Y')=-4m+\min(t,2v)
       =-(2m+\max(r,2h))=-S .
\]
The already selected overlap orientation
\(\lambda_D=\xi\unr_L(-\delta_d)\) gives precisely
the sheet sign \((-\delta_d)^S\) in the physical expression,
even when the new shell differs from that for the aligned
label. Thus the formulas stipulated by the two re-centring
calculations agree with the complete arithmetic phase for every
label of the fixed common test coefficient.

For any originally saturated polynomial \(v\ge(t+1)/2\),
the first part proves it is itself a maximizing polynomial for the
fixed source coefficient. Take it as the backward approximant.
The construction of \(\alpha\) in
Lemma~\ref{rev-even-collision-saturated} preserves the rank-two
input \(\chi\tau_0\), hence its quartic Fourier transform.
The common oriented field label is the one from
Proposition~\ref{rev-even-aligned-sign}.
We apply the just-proved fixed-common-coefficient result with its
quadratic field label. This proves the comparison for
every saturated polynomial and all its field characters.
\end{proof}

\begin{proposition}[The remaining finite angular sums]
\label{rev-even-angular-identity}
In each nonsaturated equal-leading shell one can choose a
representative of the same test for which the restricted sum
equals the full rank-two angular sum. The resulting comparison
of local factors retains the quadratic phase on the last unit quotient.
\end{proposition}
\begin{proof}
Take the source type of Proposition~\ref{rev-even-simple-character}, let \(t=2j-1\), \(u=2m-t\),
\(a=(m+1)/2\), \(b=\lceil(u+1)/4\rceil\). In the notation of
the positive-collision proof assume
\[
 1\le v=v_E(Q)<\min(a,t/2),\quad 2v>j,\quad {j_{\rm d}}=a-v<b.
\]
The early case \({j_{\rm d}}\ge b\) is already covered by the angular sum of Lemma~\ref{lem:period-quartic-angular-cells}, with the normalization proved in Proposition~\ref{rev-period-prop-15}. If instead \(v\ge a\) the fixed test admits
the source maximizing polynomial as an ordinary presentation by
Lemma~\ref{lem:period-common-ordinary-presentation} and the saturated-presentation result applies.

We use the same projected quartic vector with shifted chain
weights \((0,1,v,v+1)\). The Section~\ref{rev-period-calc-15} test row and column
conditions first cut to the cells of \(U_{E_Z}^{{j_{\rm d}}}/U_{E_Z}^a\), the
dual translated by \(M_B^{-1}\). The upper-block support
in Proposition~\ref{rev-even-aligned-period} improves these two cuts to \(U_{E_Z}^{b}/U_{E_Z}^a\).
Indeed Proposition~\ref{rev-even-aligned-period} gives \(g\in N_2M_{U_E^b}H_2\) for every original supported term. Its bottom row lies in
\(e_2^t+e_2^t P_2^b\); on test support
\(N_2 E_Z^\times H_2\) this forces the test multiplier into
\(U_{E_Z}^b\). In the dual apply the same fixed-first-column
bound after inserting \(M_Y\); the trailing upper factor preserves
the column lattice \(\pp^b\) and fixes \(e_1\).
The restricted inverse column of \(gM_B\) consequently forces its
test multiplier into the same \(U_{E_Z}^b\). The matrix \(M_B\) normalizes \(H_2\) by the normalizer calculation in \S\ref{rev-period-calc-15}. The multiplier bounds use the source and test fields separately; equality of their extended compact groups is not assumed.

On this entire smaller subgroup the two diagonal recursion
laws apply. All of the rational Section~\ref{rev-period-calc-18} estimates used in the earlier
proof remain valid on replacing the lower bound \({j_{\rm d}}\) by \(b\):
one has \(b+v\ge a\), \(2b+j\ge2a\), and \(j>v\).
Thus the original and dual angular functions are exactly the ones
of Section~\ref{rev-period-calc-15} restricted to this subgroup, with
\(F_-(q)=F_+(q^{-1})^{-1}\). Their sums over the subgroup
could vanish for the initial choice of polynomial; neither is
replaced by the nonzero sum over the larger group.

For each test, write
\(\delta=\delta_0+\delta_1Z\in\pp_{E_Z}^a\);
replace \(g_Z\) by \(g_{Z'}=g_Z+T(\delta_0+\delta_1 W)\).
This leaves the test unchanged, with \(\lambda'\) the
restriction of its inducing character. It leaves \(v\)
unchanged since \(a>v\). Writing \(q_Z=A+BZ\), \(q'=A+BZ'\)
and \(q_x=A+Bx\) on the new cells, the Section~\ref{rev-period-calc-15} original summands obey
\begin{equation}
 \frac{F'_+(q')}{F_+(q_Z)}
       =\psi_0\big(T^{1-a}\delta(q_Z-1)\big),\qquad
                         \psi_0=\psi_F\circ[Z].              \label{rev-even-eq-46-1}
\end{equation}
To verify this, put \(L=M_{q'}-M_{q_Z}\in P_2^{a+b}\).
The change in the source ordinary exponent is
\(\tr(M_x L M_{q_x}^{-1})\); that from the test
field label is \(-\tr(M_Z L M_{q_Z}^{-1})\).
Their sum is invisible, by \(M_Z-M_x\in P_2^{v+1}\),
\(M_{q_Z}M_{q_x}^{-1}-I\in P_2^{b+v}\), and \(b+v\ge a\).
The upper change involving \(L M_Q\) is also invisible: its depth is at least \(a\), so the middle-root multiplier remains \(T\). What is left
is precisely the coefficient of \(Z\) in
\(T(q_Z-1)\delta\), paired with \(\psi_a\), since the first
column of the new upper shear is the coefficient vector of
\(Q+\delta_0+\delta_1x\). This proves \eqref{rev-even-eq-46-1} on all cells.
Coefficient lifting gives a bijection between the cells.

As \(\delta\) varies, the right side of \eqref{rev-even-eq-46-1} gives the full
additive dual of \(\pp_{E_Z}^b/\pp_{E_Z}^a\),
since \(v_E(T^{1-a}\delta)\ge2-a\) and the conductor ideal of
\(\psi_0\) is \(\pp_{E_Z}^2\). By finite Fourier inversion,
choose \(\delta\) making \(A'=\sum_{q'} F'_+(q')\ne0\).
Then the analytic answer is
\[
 q^{(4m-2v)(1/2-z)}
 \lambda_D(g_{C'}(\beta))^{-1}\lambda'(f_\beta(C'))^{-1}
                        \overline{A'}/A' .
\]
This retains all finite characters and both endpoint
values in a nonzero denominator, with exact column volume \(q^{-v}\)
and dual determinant \(q^{2v}\). In the stated shell the integral reduces to this finite sum. Its value is the arithmetic factor of Lemma~\ref{rev-even-collision-saturated}. We use the
notation of the late ordinary reduction and the saturated
arithmetic formula in Lemma~\ref{rev-even-collision-saturated}. Thus \(r=2m-t\), \(a=(m+1)/2\),
\(1\le v<\min(a,t/2)\), \({j_{\rm d}}=a-v\),
\(b_H=\lceil(r+1)/4\rceil\), and the angular integrals over the
two cells are the restrictions of Section~\ref{rev-period-calc-15}'s \(F_+,F_-\)
to \(H'=U_{E_Z}^{b_H}/U_{E_Z}^a\) inside
\(H=U_{E_Z}^{j_{\rm d}}/U_{E_Z}^a\). Treat \({j_{\rm d}}<b_H\), the other case already
being the sum of Lemma~\ref{lem:period-quartic-angular-cells}, with the normalization proved in Proposition~\ref{rev-period-prop-15}. We use \(b_\infty\) for the inverse Fourier
coordinate, to distinguish it from \(b_H\).

On the unique cancelling tame sheet let \(K_\tau\simeq K\) be its
identification over \(k((1/b_\infty))\), and
\(\kappa=\chi\theta_2^{\rm coll}\).
The earlier norm calculation gives its Swan \(J=m-v\ge a\).
On \(U_K^a\) the old scalar centre is \(C+C_2^{\rm coll}\).
Choose an ordinary centre \(c\) of \(\kappa\) on its own
strict upper half, at \(db_\infty/b_\infty\). Then
\(\Delta=c-(C+C_2^{\rm coll})\in\pp_K^{1-a}\).
Transport \(\Delta\) to \(K_\tau\) using this sheet and put
\[
 C'_2=C_2+\Delta,\qquad T'_2=b_\infty/C'_2,
          \qquad Z'=b_\infty(T'_2)^{a-1}.
\]
This is an allowed presentation of the same quadratic test. The
coefficient of \(\theta_2\) on \(U_{K_\tau}^a\) is unchanged and
the test label is now \(\zeta'_2=\theta_2 \AS(C'_2)\).
Lemma~\ref{lem:quadratic-fourier-normalization} identifies the normalized test uniquely: the inverse tame
cover, its character and Fourier sign have not changed.
The element \(Z'\) is a uniformizer and \(T'_2\) has depth two.
Its monic quadratic polynomial \(g_{Z'}(W,T'_2)\) is Eisenstein
with integral coefficients. Both \(T'_2/T_2\) and \(Z'/Z\) lie
in \(U_{K_\tau}^a\), since \(v_{K_\tau}(C_2)=-m\) and
\(m+1-a=a\). Evaluate this polynomial instead at \((Z,T_2)\).

Each term changes by depth at least \(2+a\): this follows
termwise from its two integral coefficient series in \(T'_2\),
the zero constant term of both series, and the above two ratios.
Consequently the original polynomial change has form
\(g_{Z'}-g_Z=T(\delta_0+\delta_1W)\),
\(\delta_0+\delta_1Z\in\pp_{E_Z}^a\).
This is exactly the allowable companion change, and the original
positive defect \(v<a\) persists. The new colliding sum is
\(D=C+C_2^{\prime\,\rm coll}=c\) \emph{exactly}.

The two physical truncated sums in this particular
presentation equal the two angular sums, with nonzero values.
For each character of \(H/H'\) extend it to a character \(\phi\) of
\(E_{Z'}^\times\) trivial on \(U^{b_H}\); this is possible by the finite
abelian character extension property and an arbitrary unramified value.
Let \(\phi_2\) be its transfer under the physical field identification
\(E_{Z'}\to K_\tau\), \(T\mapsto T_2', Z'\mapsto Z'\).
Changing the original label to \(\zeta'_2\phi\) therefore
changes the inverse character to \(\theta_2\phi_2\), with the same
coefficient and test field. Since \(r<2J\) and \(r\) is odd,
\(2b_H\le J+1\), hence \(2\Sw\phi_2<J\).
On every noncolliding component the scalar product of the two
reference inputs has odd Swan \(m\) and the displayed ordinary
centre \(D_{\zeta}=C+C_2^{\prime\zeta}\). On the unique colliding
component it has exact Swan \(J\) and centre \(D=c\).
The Tate perturbation by this shallow character at \(db_\infty\)
is, on each component, its value at \(b_\infty/D_\zeta\).
Indeed at the logarithmic differential and a centre the
unperturbed stationary support is \(U^{\lceil J/2\rceil}\) (or
\(U^{\lceil m/2\rceil}\)), where the perturbation is trivial.
This includes the even midpoint when \(J\) is even.

Let \(\tau_*\) denote the known rank-two reference with old original coefficient \(C\) and label \(\zeta_*=\chi \AS(C)\). For this
pair set \(F_0=g_{C'_2}(C)\), \(G_0=f_C(C'_2)\).
By \eqref{rev-odd-eq-16-2} and the tame cross factors in the proof of Proposition~\ref{prop:two-fourier-pairing}, the ratio of its two
physical Weil factors, before and after changing the test label,
is
\begin{equation}
 \frac{\eps(\tau_*\otimes W_{2,\phi})}
      {\eps(\tau_*\otimes W_{2})}
   =\frac{\phi_2(T'_2)^2}{\phi_2(c_*)}
                 \phi_2(b_\infty^d/n_2D)
   =\phi(G_0)^{-1}.                                                \label{rev-even-eq-47-l}
\end{equation}
Here \(n_2D\) is the product norm to \(K_\tau\) of all the sheet
centres, including the collision. On constant components the
shallow characters are exactly their norm pullbacks under the
\emph{test} embedding; this gives the single product norm shown. The
first two factors in \eqref{rev-even-eq-47-l} are the changed test determinant and the
tame cross-unit of the reference. The sheet normalization signs
agree since the two conductors agree. The last identity is the
two-map norm identity
\(G_0\doteq c_* n_2D/(b_\infty^d(T'_2)^2)\); its omitted
unit has test depth at least \(m\) and is also trivial under
\(\phi\). Equation~\eqref{rev-even-eq-47-l} determines the character only on the test embedding; the other inverse sheet requires transfer. No rank-four correspondence occurs in \eqref{rev-even-eq-47-l}.

The equal-rank equation of Lemma~\ref{lem:period-equal-rank-angular-cells} at the same logarithmic character, together with Proposition~\ref{prop:local-quadratic-aligned-coefficients}, evaluates the left side of \eqref{rev-even-eq-47-l} as
\(\phi(G_0)^{-1}G_{-,F}(\phi)/G_{-,F}(1)\). Therefore all the
normalized angular sums \(G_{-,F}(\phi)\) are identical, with
their entire phase. On the physical sum changing the label
multiplies the free summand by its character at \(q\) (or at
\(q^{-1}\) under the inverted convention); the field endpoint
has already been extracted. Average over the full dual of
\(H/H'\), using its orthogonality relation. This proves
\[
       \sum_{q\in H'} F_-(q)=\sum_{q\in H}F_-(q)\ne0 .
\]
Lemma~\ref{lem:quadratic-angular-inversion} gives the identical conclusion for \(F_+\).
In particular the physical angular phase of the late reduction
is exactly \(G_{-,F}(1)^2\) in this one presentation.

This is also the arithmetic correction to the quartic endpoints. In the rank-two reference Plancherel
calculation take the local Tate factors on the noncolliding
sheets and on the colliding sheet divide its factor by the
formal centred value \(\kappa(b_\infty/D)\Psi\Res_K
D\,db_\infty/b_\infty\). Their quotient is
\(\kappa(c)\eps_K(\kappa)\) up to a binary sign; the divisor
normalization and raw geometric signs are binary and disappear
on squaring. Equivalently use the earlier comparison to
\(\eps(\tau_*W_2)^2\) directly: the scalar-leading rank-two
GJ ratio on the colliding sheet has its centre \(D=c\),
so all formal labels and ordinary terms in the earlier four-norm
proof apply with no centre-change error. Off the diagonal the
same ordinary ratios apply. Consequently the quartic phase
is \(\xi(g_{C'_2}(\beta))^{-1}\zeta'_2(f_\beta(C'_2))^{-1}
G_{-,F}(1)^2\). The original field action there is the even scalar
and the spectral power is \(q^{(4m-2v)(1/2-z)}\). This proves
the comparison in every remaining nonsaturated shell of this
late band.
\end{proof}

\subsection{Scalar-dominant ramified quadratic tests}

\subsubsection{The scalar-leading endpoint and the Artin--Schreier restriction}

\begin{proposition}[The scalar-leading endpoint and even scalar depths]
\label{rev-even-balanced-scalar}
A scalar-leading ramified test of even scalar depth has matching factors.
\end{proposition}
\begin{proof}
The fixed even source
has \(s=2m>4,\ d=m-2,\ \alpha=m/2\) and data
\(L/E,\beta=C+\gamma,\xi_D,\xi\) of Section~\ref{rev-section-A20}. Let the test be
\(V=\tau_2\mu\), where \(\tau_2\) has odd minimum \(n\) and half-integral break \(b_2=n/2\) and
\(\mu\) has integral Swan \(h>b_2\). We use test type field \(L_2/F\),
physical parameter \(t_2\), coefficient \(\gamma_2\), original label
\(\zeta_2\), and test label
\(\lambda_V=\zeta_2(\mu\circ N_{L_2/F})\). Write \(c(t)\) for its
scalar ordinary coefficient, \(D=\gamma_2+c(t_2)\);
\(f_\beta(Y)=N_{L/F}(Y+\beta),\ g_D(Y)=N_{L_2/F}(Y+D)\).
There is no equality \(h=\alpha\).

The physical formulas on the fixed type are
\begin{equation}
 \begin{array}{ll}
 \eps(\pi\times V)=
      \xi(g_D(\beta))^{-1}\lambda_V(f_\beta(D))^{-1},
                                      & b_2<h<\alpha,\\[2mm]
 \eps(\pi\times V)/\eps(V)^4=
      \xi(g_D(\beta))^{-1}\lambda_V(f_\beta(D)/D^4)^{-1},
                                      & h>\max(\alpha,b_2).
 \end{array}                                                       \label{rev-even-eq-31-1}
\end{equation}
All \(\eps\)'s in the displayed phase formulas are at the unitary
centre. Their spectral exponent is \(8\max(h,\alpha)\). Both
source field evaluations are even-valued and use the scalar
Heisenberg action. For the first formula twist the \emph{automorphic}
source by \(\mu\) and use the lower-break period of Lemma~\ref{rev-even-distinct-native}
on \(\pi\mu\times\tau_2\). Here \(\beta'=\beta+c(T)\);
put \(a=(m+1)/2\) and \(z=T^ac(T)\in T\OO_F\).
The substitution
\[
 X\mapsto X+z,\qquad
 (p_*,n_*)\mapsto(p_*,n_*+p_*z+z^2)
\]
permutes the admissible approximations and preserves
\(X^2+p_*X+n_*\) exactly in characteristic two. Thus the
same \(b_0\) and defining defect work, and each coordinate
pair changes by the upper shear of entry \(z\). Twisting
the vector by the determinant leaves its unipotent law
and the commutator unchanged. On \(1+P^{m+1}\) the trace
has ground order at least \(\lceil a/2\rceil>h/2\) and
each higher characteristic coefficient has order at least
\(a>h\), by the period-four filtration. This gives the
ordinary law for \(\beta'\) even at \(h=a-1\).
The field action at the required even valuations is
\(\xi(\mu\circ N_{L/F})\).
We use \(g_{\gamma_2}(\beta')=g_D(\beta)\),
\(f_{\beta'}(\gamma_2)=f_\beta(D)\) and equality of the two
resultant norms to obtain the first line. This transfers the Rankin--Selberg test and makes no assertion about correspondence
for a newly assigned quartic source.

For the second formula use the ramified case of
\eqref{rev-even-eq-26-2} with \(C=D\) and \(\lambda_2=\lambda_V\).
Indeed \(h>\max(\alpha,b_2)\) gives
\(h\ge\max((m+1)/2,(n+1)/2)\), exactly the two inequalities
used there. In particular the same calculation retains the
middle character for even \(h\) and the full test fourth power.

Here one can vary the scalar ordinary coefficient while fixing
the type data. Write \(P=\beta+\gamma_2+c(T)\) in
\(L\otimes_F L_2\) and change \(c\) by \(u\), with
\(v_F(u)\ge-\lfloor h/2\rfloor\).
For \(h<\alpha\), \(Y=u/P\) has valuation \(>\alpha/2\) on
every pair of roots. Thus the relative norms of \(1+Y\) reach
the ordinary cutoffs \(m+1,(n+1)/2\) and the ground norm
reaches \(\lfloor h/2\rfloor+1\). The higher terms have valuation
\(>\alpha\), and the combined linear argument is, up to sign,
the trace of \(PY=u\) from a rank-eight algebra, hence zero.
For \(h>\alpha\), insert Lemma~\ref{lem:quadratic-high-scalar-gj}
to the fourth power. The scalar norm is then that of \(P/c(T)\).
The calculation with \(Y'\) in
Lemma~\ref{lem:quadratic-scalar-as-descent} applies with the
source cutoff \(m+1\), since \(4v_F(Y)\ge2h>m\) and the
source label is ordinary there by Proposition~\ref{rev-even-simple-character}.
Thus even the last free scalar digit at even \(h\) does not change
the product.

First take \(n\ge3\) and \(h\) even, and take \(\mu\)
with trivial tame and unramified parts. Those parts can always be absorbed into the odd
rank-two \(\tau_2\) by lower-rank scalar covariance. As in the
even-source scalar calculation, use the tame reference
\(P\) on \(E\) matching the whole opposite germ of the lower
rank-two \(\rho\), write \(\omega_*=\det P,\ 
\Xi_*=\chi^2\omega_*\), \(R_*=\Ind_E(\chi P)\),
and \(W_*\) for its wild Fourier block. Its original-to-reference
determinant and origin-stalk ratio is \(B/B_*\) as in Section~\ref{rev-section-A20}.
In particular
\[
 (B/B_*)^2=\xi_D(\beta)^{-2}\Xi_*(C)^2,\qquad
            (\det\rho/\det P)(b)=1 .
\]

Apply Lemma~\ref{lem:even-scalar-fourier-transport} in
rank two with odd Swan \(n>2\). Its displacement is
\(2h-n>0\), so it applies also when \(h>n\). No upper
bound from the two-block comparison in
Proposition~\ref{rev-odd-even-pair-result} is needed.
The sign \(\nu\) of the lemma occurs on both sides and
cancels since the tame cover is totally ramified and
Fourier transform commutes with constant twists. We obtain
\[
 H_V=\Ind_{Z/B}(g_\mu\,\eta\,W'_2),
 \qquad B(z)=zc(z),\quad \eta=\mu_z\AS(c(z)),
 \quad {\mathcal{D}}=zB'(z)/B(z).
\]
Here \(Z=k((z))\) has tame degree \(h-1\) over the spectral
field at \(b=\infty\); \(g_\mu\) is the Gauss line. The
rank-two odd block \(W'_2\) has its original field \(L_2\) with
the new map \(z=t'_2\) given by
\(B(t'_2)=B(t_2)+t_2\gamma_2\). Its ordinary coefficient and
label in \(dz/z\) are
\[
   \gamma'_2={\mathcal{D}}(t'_2)B(t'_2)(1/t_2+1/t'_2),\qquad
   \zeta'_2=(\zeta_2\AS(\gamma_2))\,
                        \eta(t_2)/\eta(t'_2).
\]
In particular \(\zeta'_2\eta(t'_2)
 =\lambda_V\AS(\gamma_2+c(t_2))\). These are the
field characters of \eqref{rev-odd-eq-20-1}. Here
\(g_\mu\) retains the arithmetic Gauss line until the
relative comparison below.

Fourier-pair the same quartic and reference sheaves with the
canonical extension of \(V\) at \(X=\infty\), restoring the
constant twist as in Lemma~\ref{rev-even-determinant-gj}.
The test is tame at zero and its break \(h>1\) at infinity
makes its Fourier transform lisse on the finite \(b\)-line. The ratio is
\begin{equation}
 \frac{\eps(WV,dT/T)}{\eps(W_*V,dT/T)}
  =(B/B_*)^2\frac{\eps_0(RH_V,db)}
                       {\eps_0(R_*H_V,db)} .                   \label{rev-even-eq-32-2}
\end{equation}
Indeed the common \(b=0\) factors cancel, as do the common tame
parts of the \(X=\infty\) source. At \(X=0\), using zero extension
of the test, its tame rank two gives \((B/B_*)^2\) with \(dX\).
The opposite tame Fourier block of the test at \(b=\infty\)
gives exactly this same ratio by the already proved tame variation
of \(R/R_*\); on every orbit apply the two-perturbation formula
to \(\chi,\rho-P,\nu-1\) over \(E\), since \(r/2+0<m\).
The unramified orbit multipliers cancel by equal Swan. The remaining
\((B/B_*)^2\) in \eqref{rev-even-eq-32-2} is the determinant factor for conversion
from \(dX\) to \(dT/T\).

On a component \(M_i\) of \(E\otimes_B Z\) let \(e_E,e_Z\)
be the tame ramification indices over \(E,Z\); their ratio is
\((h-1)/d\). The scalar \(\Theta=\chi_{M_i}\eta_{M_i}\) has
Swan \(J=\max(me_E,he_Z)\), since equality would require \(2h=m\).
This scalar strictly dominates both rank-two slopes
\(re_E/2,\ ne_Z/2\). Let \(k_i\) be the residue field of
\(M_i\), \(f_i=[k_i:k]\). Choose uniformizers \(x,w\) of
\(M_i\) separately so that \(u/x^{e_E},z/w^{e_Z}\in k_i^\times\),
by taking odd roots of principal units. First extend constants
by Theorem~\ref{thm:quadratic-unramified-unit-lift}, then apply
\S\ref{rev-section-B19} in the respective coordinates. The two
labels are the norm pullbacks of \(\xi_0,\zeta'_2\) times
unramified characters of values
\[
 (-1)^{f_i-1}\delta_{e_E,k_i},\qquad
 (-1)^{f_i-1}\delta_{e_Z,k_i}.
\]
Indeed the norm through the totally ramified step preserves
the valuation. At \(r=1\), \(v=u\gamma\) is a uniformizer
of \(L\), with \(u=v^2 A(v)\) for a unit \(A\).
The finite-zero input is the full \(\xi_0\AS(\gamma)\)
in \(v\), with ordinary differential \(\gamma\,dv/v\).
No replacement of \(A\) by its constant term is needed. The
new inverse pole is \(e_E-2>0\) if \(e_E>1\), and otherwise
there is only a rescaling. On the test side \(ne_Z>2\).
Even at \(n=3,h=2\) one has
\(t'_2=t_2/(1+t_2^2\gamma_2/c_2)\) and
\(\gamma'_2=\gamma_2(1+t_2^2\gamma_2/c_2)\), where
\(c(t)=c_2/t^2\), so the odd pole is preserved.

Now \(db/b=dx/x={\mathcal D}\,dw/w\), with \({\mathcal D}\)
a unit. In the common character for \(db/b\) the coefficients
are \(\gamma,\gamma'_2/{\mathcal D}\). This unit change
leaves the ordinary matrix characters and the field labels
unchanged, since it cancels inside the trace pairing. For
either odd pole \(s=re_E,ne_Z\) the coefficient is minimal.
The field character and the matrix character on
\(1+\frP^{(s+1)/2}\) agree on their intersection by the
ordinary law. Their product gives the minimal type by
\cite{BK}, since the quadratic error has trace in the maximal
ideal and the field centralizes the coefficient.
Lemma~\ref{lem:quadratic-fourier-normalization} identifies
its parameter with the corresponding normalized block.
The ordinary coefficient of \(\Theta\) is \(C+c(z)\)
by the tame norm derivative.

Apply Theorem~\ref{thm:local-ramified-quadratic-pairs}
and Lemma~\ref{lem:native-quadratic-high-scalar} on \(M_i\),
with \(\Theta\) on the second quadratic minimum. Indeed
\(J>\max(re_E,ne_Z)/2\), including when the original minima
have equal break. Divide by the corresponding factor against
\(P\). In the quotient by the square of the standard factor
of the twisted second block, apply the tame variation in
the proof of Proposition~\ref{prop:local-quadratic-dominant-scalar}.
It only needs \(ne_Z/2+0<J\) and gives
the inverse determinant at \((C+c(z))^2\) for \(db/b\).
This agrees with evaluation at the quadratic norm of \(Y_0\)
over \(M_i\), since their ratio is principal by \(ne_Z/2<J\).
Multiplying over the components gives
\begin{equation}
 \xi_0(N_1Y)^{-1}\,
 \omega_*(N_{2,0}Y_0)\,
 \chi\left(NY/(N Y_0)^2\right)^{-1}
 [\zeta'_2\eta(t'_2)](P_2)^{-1},
 \label{rev-even-eq-32-3}
\end{equation}
where
\[
 Y=b(1/T+1/t_2),\qquad Y_0=b(1/T_0+1/t_2),\qquad
 P_2=N_{L/B}Y/(N_{E/B}Y_0)^2 .
\]
The norms are taken in the algebras
\(L\otimes_B L_2,\ E\otimes_B L_2\), with
\(b=B(t'_2)=B(t_2)+t_2\gamma_2\), and \(N_1\) over \(L\),
\(N_{2,0}\) over \(E\). In the argument of \(\chi\) the numerator
is the total norm to \(E\) of \(Y\), the denominator the square
of the total norm to \(E\) of \(Y_0\). The \(Y,Y_0\) equations
follow by adding the test coefficient \(\gamma'_2/{\mathcal{D}}\)
to \(C+c(z)\) or \(\beta+c(z)\). All degree conventions use
finite-algebra determinant norms, including nonreduced tensor
components.

Normalize valuations by \(v(M_i^\times)=\mathbf Z\).
In every embedding \(Y_0\) has order \(-J\), whereas
\(\gamma\) has order \(-re_E/2>-J\). Thus \(Y/Y_0\) is
principal. The norm over the quadratic test has order \(-2J\)
in this normalization, hence even order on the first quadratic
field. The norm of \(Y/Y_0\) over the first quadratic field
is principal on the test field. This removes both signs before
combining components. The induction constants cancel between
equal ranks. Both tensor products have rank four and pure break
\(J\) on this component, so \(g_\mu\) cancels with its full
unramified exponent.

In \eqref{rev-even-eq-32-3} the AS factor at \(P_2\) is \(\AS_L(\beta)\)
on \(N_1Y\), since \(Y=\beta+\gamma_2+c(t_2)\), and the
reference is squared. This follows from \(Yd\log Y=dY\) and
norm--residue compatibility. Conversion \(db/b\) to \(db\)
contributes only the determinant quotient on \(b\), which is
one by opposite reciprocity for the two rank-two sources.
After the factors in \eqref{rev-even-eq-32-2}, what remains is exactly
\begin{equation*}
 \xi(\beta^2 N_1Y)^{-1}\,
    \Xi_*(C^2 N_{2,0}Y_0)\, \lambda_V(P_2)^{-1}.                 
\end{equation*}
We apply the preceding two-formal-map norm lemma on \(L_2\) with
maps \(t_2\) of degree two and
\(V_2=1/(B(t_2)+t_2\gamma_2)\) of degree \(2(h-1)\).
The numerator and reference identities are
\[
 \beta^2 N_1Y=b^{2h}g_D(\beta)\,J_2(T,1/b),\qquad
 C^2 N_{2,0}Y_0=b^{2h}g_D(C)\,J_2(T_0,1/b).
\]
Indeed on \(t_2=T\), \(B(t_2)+t_2\gamma_2=T(c(T)+\gamma_2)\),
giving the required test polynomial. The two units have
constant restrictions to both axes. Their first possible
nonconstant term is a residue scalar times \(T/b\) or \(T_0/b\);
higher mixed terms have strictly greater depth. The field
label \(\xi\) kills this increment since at depth \(2m\) its
ordinary pairing multiplies it by \(\beta\) to an integral
element with scalar leading residue, of trace zero in the
total degree four. The reference \(\Xi_*=\chi^2\omega_*\)
kills \(U_E^m\). The constants and \(b^{2h}\) cancel by
opposite reciprocity.

On the other side the two formal-map
lemmas on \(L,E\), divided as in the scalar proof, give
\[
               P_2=J_{\rm rel}\, f_\beta(D)/f_C(D)^2 ,
\]
where \(f_C\) is the quadratic polynomial over \(F_0\),
and \(J_{\rm rel}\) has unit constant one. Here its first
possibly nonzero digit is a residue scalar times
\(t_2/(B(t_2)+t_2\gamma_2)\), of degree \(2h>n\) on \(L_2\).
It is killed by \(\zeta_2\). Its leading term is
\(t_2^h/c_h\) times the residue scalar, because \(h>n/2\).
Thus its quadratic norm is trivial modulo physical depth
\(h+1\): the scalar leading residue has multiplicity two in
characteristic two. The entire \(J_{\rm rel}\) is killed also
by \(\mu\circ N_{L_2/F}\). Hence
\[
 \frac{\eps(WV)}{\eps(W_*V)}
       =\xi(g_D(\beta))^{-1}\Xi_*(g_D(C))\,
                     \lambda_V\big(f_\beta(D)/f_C(D)^2\big)^{-1}.
\]

To recover the absolute factor, identify \(F_0\) with \(F\)
by \(T_0\leftrightarrow T\) and use a subscript \(f\) for
extension of constants of degree \(f\). A Frobenius orbit in
\(P\) induced from a line \(\varphi\) on \(E_f\) gives, by
commutation of Fourier transform with constant induction,
the induction of the odd rank-two block with data
\[
 T_0=b/C,\qquad C,\qquad
 \lambda_\varphi=\chi_f\varphi\AS_{E_f}(C)
\]
up to the unramified sign \(-\delta_{d,k_f}\) of
Lemma~\ref{lem:even-rank-fourier-normalization}. Indeed the
AS factor restores the field label from the Fourier input.
Here \(\chi_f,\mu_f\) denote norm pullbacks. Put \(G=g_D(C)\).
For the normalized block paired with \(V_f\), the contribution
over \(F_f\) by Theorem~\ref{thm:local-ramified-quadratic-pairs}
is
\[
 \lambda_\varphi(G)^{-1}
 \begin{cases}
 \lambda_{V,f}(f_C(D))^{-1},&h<\alpha,\\
 \lambda_{V,f}(f_C(D)/D^2)^{-1}\eps(V_f)^2,&h>\alpha ,
 \end{cases}
\]
where \(\lambda_{V,f}\) is the field label of the restricted
test. In the first case transfer \(\mu_f\) to the source by
Lemma~\ref{lem:quadratic-fourier-normalization} and apply
Lemma~\ref{lem:native-quadratic-resultant} since \(n<2h<m\).
The new coefficient is \(C+c(T_0)\), and its extra character
on \(G\) transfers to the test by
\(N_{E_f/F_f}G=N_{L_{2,f}/F_f}f_C(D)\), the determinant of the
same multiplication on the tensor algebra. The second case is
Lemma~\ref{lem:native-quadratic-high-scalar}.

The two test arguments have valuations \(-2m\) and zero in
their respective ranges, so the sign in
\eqref{eq:quadratic-unramified-type-label} disappears.
Also \(\eps(V_f)^2=\eps(V)^{2f}\) by induction and the product
of the unramified twists, whose sign is squared.
The raw sign occurs to the even tensor Swan \(4\max(h,\alpha)\),
and the unramified induction constant to the fourth power is one.
Since \(v_E(G)=-4\max(h,\alpha)\), the permutation sign in
\(\det P\) is trivial there. The AS lines contribute their
square since the orbit lengths sum to two. Thus
\(\prod_\varphi\lambda_\varphi(G)=\Xi_*(G)\), and the test
characters give the square of the ground value. Combining with
the preceding ratio yields \eqref{rev-even-eq-31-1}
in both ranges for \(W\), with arbitrary scalar tame parts as
explained above. The needed rank-two data and odd-block
covariance are established lower-rank inputs. No independent
quartic source-twist covariance was used.

We now give a separate argument for the outer ranges,
including \(n=1\), valid in either parity of \(h\).
If \(\max(h,\alpha)>n=2b_2\), strict determinant stability on
\(W\mu\) replaces \(\rho_2\) by \(1\oplus\omega_2\).
At equality \(h=n\ge\alpha\), apply the central-weight wild
Brauer argument Section~\ref{rev-odd-boundary} to \(W\); its inducing extensions make the
lower-break inequality strict for \(\rho_2-(1\oplus\omega_2)\).
The arithmetic answer is \(\eps(W\mu)\eps(W\mu\omega_2)\),
computed by the scalar results. For both endpoints set \(H=\beta+c(T),\ b'=\max(h,\alpha)\),
\(p=\Tr\gamma_2,\ n_0=N\gamma_2\).
The unit \(g_{\gamma_2}(H)/H^2=1+p/H+n_0/H^2\) is ordinary
for the twisted field character and has exponent the trace
of \(p+n_0/H\). The first trace is zero and the second positive
if \(b'>n\); at \(b'=h=n\) its integral residue is again repeated
four times.

The other relative unit \(f_H(\gamma_2)/NH\) has
test-field depth \(>n\); at equality its potential first
coefficient cancels because all four leading residues of \(1/H\)
coincide. Thus the remaining determinant \(\omega_2(NH)^{-1}\)
is precisely the lower scalar-twist ratio, since
\(2\Sw\omega_2<b'\). More explicitly let \(\lambda_H=\xi(\mu\circ N_{L/F})\).
In the high range the formula, after resultant transfer,
has the same two shifted endpoints as in the low range and the
additional factor \(\lambda_V(D)^4\eps(V)^4\).
The rank-two GJ formula identifies this factor with
\(\mu(c)^8\eps(\mu)^8\), since its additive trace sign is
raised to the fourth power. This is exactly the extra factor
from the square of the high quartic GJ formula. In the low range
both extra factors are one. For \(n=1\) we always have
\(b'\ge\alpha\ge3/2\), and \(\omega_2\) is tame.
Indeed \(p\) is integral and \(v_F(n_0)=-1\), so the
source increment has depth at least \(b'>b'/2\), and
the test increment has quadratic depth at least
\(2b'-1>1\). This proves the assertion at \(n=1\) without
transporting a finite-zero input by the even scalar lemma.

Likewise if \(h\ge m=2\alpha\), interchange the factors in Section~\ref{rev-odd-boundary},
using wild Brauer on \(\tau_2\) at equality. This gives
\(\eps(V)^3\eps(V\omega_W)\). In \eqref{rev-even-eq-31-1} the unit
\(g_D(\beta)/ND=1+\beta\Tr(1/D)+\beta^2/ND\)
has \(F\)-normalized depth greater than \(\alpha\).
Indeed \(T^{-h}/D\) has scalar leading residue, so
\(v_F\Tr(1/D)>h\) even at \(h=2\alpha\).
Thus \(\xi\) kills this unit. On \(f_\beta(D)/D^4\) the
test has ordinary coefficient \(D\); the first trace
vanishes as a scalar in its quadratic field, the possible
second term has positive valuation for \(h>2\alpha\), and at
equality its residue has zero quadratic trace. All further terms
have positive valuation there. Thus the remaining determinant
at \(ND\) agrees with the scalar rank-two quotient, as
\(2\Sw\omega_W<h\). Both arguments retain
arbitrary tame and unramified parts independently of their parity.

For an odd \(h\) not covered by those inequalities, the physical
calculation \eqref{rev-even-eq-31-1} still applies. The single-block transform of Section~\ref{rev-section-B20} assumes even \(h\): \(z\mapsto zc(z)\) is then tame.
At odd \(h\) its degree \(h-1\) is even. In particular the
nearby-root branch \(B(t'_2)=B(t_2)+t_2\gamma_2\), its normalized
Gaussian, and the odd tame parameterization of the common trait
cannot be carried over by changing a parity. Nor does the
fixed-input Q-Weil scalar epsilon comparison prove a rank-four
representation-level scalar covariance with the updated type
\(\pi\mu\). For \(h>\alpha\), the odd range not covered by the preceding transforms is \(\max(\alpha,b_2)<h<2\min(\alpha,b_2)\).
For \(h<\alpha\), its outstanding part has
\(b_2<h<\alpha<2b_2\). These delimitations concern this proof
of the quadratic factors; separately established special
comparisons may cover individual tests.

Suppose
\(b_2<h<\alpha\), \(h\) odd, and \(H=h+1<\alpha\).
Work over each of two sufficiently large coprime odd constant extensions,
with the data, test and coefficient pulled back by norm and trace. Choose
\(N\) finite-order scalar directions of Swan \(H\) with independent leading
residues over \(\mathbb F_2\); on the ordinary group take the coefficient
\(d_iT^{-H}\). Their product with \(\mu\) at a nonempty subset has Swan
exactly \(H\), so these vertices are known from the even case. On the
arithmetic side the base \(W\otimes\tau_2\mu\) is isoclinic of break
\(\alpha\), because the second factor has smaller break and is trivial
on the final nontrivial groups of the first. Apply \eqref{rev-odd-eq-5-1} to its
semisimple constituents and multiply. Choose \(N(\alpha-H)>\alpha\).

On the analytic side let \(A=L\otimes_F L_2\), with multiplication
norms \(N_1,N_2,N\) to \(L,L_2,F\). The entire lower formula \eqref{rev-even-eq-31-1} at
vertex \(S\) is
\[
 [\xi(N_1 Y_S)\,\zeta_2(N_2Y_S)\,\mu_S(NY_S)]^{-1},\qquad
 Y_S=\beta+\gamma_2+c(T)+\sum_{i\in S}d_iT^{-H}.
\]
Here \(c(T)\) represents \(\mu\), \(\mu_S\) includes \(\mu\),
and all terms at nonempty vertices are legitimate ordinary
coefficients by restriction of the lower character. On every
geometric embedding of the multiplication algebra, counted with
inseparable multiplicity, the relative increments have
\(F\)-valuation at least \(\alpha-H>0\): \(\beta\) alone has
pole \(\alpha\). By \eqref{rev-odd-eq-5-2} the alternating product has
relative depth at least \(N(\alpha-H)\); for the directions on the
faces containing a fixed \(i\), use \((N-1)(\alpha-H)\). The same
depth bound passes under every multiplication norm by the product
formula with inseparable multiplicities. Taking \(N\) sufficiently
large therefore kills all fixed characters and all directions.
The analytic and arithmetic alternating products both equal one,
forcing comparison at the empty vertex. All automorphic factors descend
by their odd-extension powers: the local Fourier kernel commutes
with extension of constants, the odd rank-two input and test have
unramified compatibility, field norms commute with base change,
and any unramified signs on extension of type labels cancel
on the two even-valuation field evaluations. Odd coprime descent
as in Section~\ref{rev-odd-variation} now proves \eqref{rev-even-eq-31-1}.
\end{proof}

We use Section~\ref{rev-section-A20} and Section~\ref{rev-odd-as-descent}, the absolute-trace normalization and the same fixed
physical uniformizer. Write \(m\ge3\) odd, \(d=m-2,\ S=2m,\alpha=m/2\),
\(r<2m\) the odd minimum of the rank-two inverse, and
\(\Delta=S-r\). Suppose the physical quadratic AS extension has odd
break \(h>\alpha\) and its defining quadratic character
takes value one on \(T\). This is the normalization used in
the descent below. Choose \(z\) of norm \(T\), write the physical
map as \(T=T_L(z)\) and use \(T=z^2\) for radicial comparison.
As in the proof of Lemma~\ref{lem:quadratic-scalar-as-descent},
put \(E(z)=1/T_L(z)-z^{-2}\), \(Q=z^2E\) and
\({D_Q}(z)=z^3E'(z)\). On the radicially transported
quartic field of Proposition~\ref{rev-even-quartic-field} write \(\beta,C,\gamma,\xi^\flat\) for the
old semilinear data (thus the pre-transport character is pulled
through the square norm). Write \(z_0\) for its physical parameter.

\begin{proposition}[Artin--Schreier restriction of an iterated Fourier transform]
\label{rev-even-as-restriction}
The restricted source has the higher-even two-stage form with the
same \(m,r\), and its stationary data are
\begin{equation}
 \beta'=\beta+\beta^2{D_Q}(z_0),\qquad z'=z_0,
 \qquad \xi'=\xi^\flat\AS(\beta^2Q(z_0)).        \label{rev-even-eq-49-eas}
\end{equation}
Here \(\xi'\) is the input field character before adjoining the
Heisenberg field extension of Proposition~\ref{rev-even-simple-character}.
\end{proposition}
\begin{proof}

A possible sign of the Heisenberg field extension on the odd
valuation class has no effect on even-valued quadratic endpoints;
the displayed label is the input character of Proposition~\ref{rev-even-simple-character}, before adjoining that
operator.

In the radicial square-root
variables let \(w\) be the original lower odd field parameter,
\(y=y(w)\) the old tame-stabilizer parameter, \(B=B(y)=\ell y^{-d}\),
\(b_0=b_0(w)=a w^{-(r-2)}\) the inner Fourier coordinate. It is
at zero when \(r=1\) (the Kloosterman model). All valuations below
are measured in \(w\); thus \(v(y)=2,v(z_0)=4\). Write \(\theta(w)\)
for the \emph{inverse} odd character, so \(\xi_0=\theta\AS(\gamma)\),
\(\gamma=b_0/y\), and let \(\chi_y\) denote the radicial old scalar.
Then \(z_0=B/(C+\gamma)\). The two forward ordinary kernels after
restriction give the phase
\begin{equation*}
 \theta(w)\chi_y\AS(b_0(w)/y+B(y)/z+B(y)^2E(z)).       
\end{equation*}
We use the scalar reference obtained by omitting the odd block: its
Fourier germ is an odd rank-two germ of Swan \(m\) and inverse tame
degree \(d\). Apply the single-block calculation
\eqref{eq:quadratic-as-restricted} to this reference. It requires
only \(1<m/2<h\), since \(m\) is odd and \(d=m-2\).
It gives a new inverse
scalar \(\chi'(Y)\) and new ordinary coefficient \(C'(Y)\), with
\(B'(Y)=\ell Y^{-d}\), satisfying the following exact reference
identities. Put \(z_s=B(y)/C(y)\), and let \(Y_s/y\equiv1\) solve
\[
 B'(Y_s)=B+B^2z_s^2E'(z_s),\qquad C'(Y_s)=B'(Y_s)/z_s.
\]
Then as field character sheaves, including their Frobenius lines,
\begin{equation}
 \chi'(Y_s)=\chi_y\AS\bigl(B^2(E(z_s)+z_s E'(z_s))\bigr).
                                                               \label{rev-even-eq-49-3}
\end{equation}
These are \eqref{rev-odd-eq-as-restricted} at the inverse endpoint, before multiplying by
\(\AS(C')\). The coefficient \(C'\) is ordinary for
this inverse scalar with differential \(dY/Y\).

At a new copy \(w_*\) of the old original trait, define \(Y_*/y\equiv1\)
by \(B'(Y_*)=B+B^2 z_0^2E'(z_0)\), and set
\[
       \beta'=B'(Y_*)/z_0,\quad
       \gamma'=\beta'-C'(Y_*),\quad b_0'(w_*)=Y_*\gamma'.
\]
Let \(D=4h-2m>0,\ P=S-D=4m-4h,\ K=D+2\Delta\).
The corrections \(B'(Y_*)/B-1\) and \(B'(Y_s)/B-1\) have depth
\(D\). Since \(z_0/z_s\in1+\pp^\Delta\) and
\(z^2E'(z)\) is a square series, the difference has depth at
least \(K\). Thus \(Y_*/Y_s-1\) has depth \(\ge K\).
In \(\beta^2{D_Q}(z_0)-C^2{D_Q}(z_s)\) the relative error has depth
at least \(\Delta\), the common pole is at most \(P\), and
\(P-\Delta=r-D<r\). The difference \(C'(Y_*)-C'(Y_s)\)
has pole at most \(S-K<r\). Consequently \(\gamma'\) has the
same leading term as \(\gamma\), and \(b'_0\) has the exact odd
pole \(r-2\), or exact zero of order one if \(r=1\). An odd
tame root change makes it a monomial if desired.

After applying the inverse outer Fourier kernel at \(B'(Y)\),
dividing out \(\chi'(Y)\), and applying the inverse inner kernel
at \(b'_0(w_*)\), the complete integral in \(w,y,z,Y\) has sheaf
\begin{equation}
 \theta(w)\chi_y/\chi'(Y)\;\AS
 [b_0(w)/y+(B-B'(Y))/z+B^2E(z)+b'_0(w_*)/Y].               \label{rev-even-eq-49-4}
\end{equation}
The four-dimensional chart and its special fibre are as follows. For every \(y\) in the inner chart and fixed \(w_*\), choose
nearby analytic centres \(Y_c(y),Z(y)\) from
\[
 Z=\frac{B'(Y_c)}{C'(Y_c)+b'_0(w_*)/Y_c},\qquad
 B'(Y_c)=B+B^2Z^2E'(Z).
\]
Hensel uniqueness follows since the correction \(Z^2E'(Z)\) is
a square and the derivative of the tame monomial is a unit after
leading powers are removed. Iterating at \(Y_s\) (or applying
normalized implicit Hensel) gives
\(Z/z_s-1=O(w_*^\Delta),\ Y_c/Y_s-1=O(w_*^K)\):
first the normalized right-hand error at \(Y_s\) gains \(2\Delta\)
by the square identity, then the derivative on the left is a
unit. All higher divided derivatives in relative \(y\) have the
same filtration bounds, by the integral implicit power series in
the relative \(y\)-variable. At \(y=y(w_*)\) the centres are
\(Y_*,z_0\).

Around these moving centres take relative variations of \(Y\) and
\(1/z\) of respective \(w_*\)-depths \(A>S/2\) and \(S-A>0\),
choosing \(A\) close enough to \(S/2\) that \(2(S-A)>P\).
Clear all dyadic denominators radicially. The ordinary linear
variation of \(\chi'\) applies at \(A>S/2\). The \(Y\)-derivative
of \eqref{rev-even-eq-49-4} then vanishes by the first centre equation, and its
\(z\)-derivative by the second. The \(Y^2\) variations have
valuation \(2A-S>0\); the terms quadratic in the relative \(z\)
variation have valuation at least \(2(S-A)-P>0\). The sole
remaining term is the mixed variation of \(-B'(Y)/z\) with
unit leading coefficient (\(d\) odd). The two-dimensional
special phase is a hyperbolic plane independently of the other
two coordinates; its leading coefficient is constant along
the remaining affine special plane.

On installing these centres the \(y\)-dependent part other
than \(b_0(w)/y\) is, by \eqref{rev-even-eq-49-3},
\[
 \frac{\chi'(Y_s)}{\chi'(Y_c)}\AS\big[
 b'_0(w_*)/Y_c + B^2( E(Z)+ZE'(Z)+E(z_s)+z_s E'(z_s))\big].
\]
In the additive expression replace \(b'_0/Y_c\) by \(b'_0/y\):
the error has pole strictly smaller than \(r\). The displayed
\(B^2\)-difference has pole at most \(P-\Delta<r\), with the
same bound on each divided relative derivative in \(y\).
The two remaining chart coordinates are relative changes in
\(w\) of depth \(A_0>r/2\), and in \(1/y\) of depth
\(B_0=r-A_0\) just below \(r/2\). Make \(A_0\) sufficiently
close that twice \(B_0\) exceeds every just-mentioned error pole,
\(K+B_0>m\) and \(K+2B_0>S\). These inequalities are possible:
\(K+r/2>m\) and \(K+r>S\) follow from \(4h>2m>r\).

For exact treatment of the relative multiplicative character let
\(U=1/Y_c, V=1/Y_s\); the finite linear-unit quotient is
\((1+US')/(1+VS')\), up to inversion. Its coefficient of degree
\(j\) in \(S'\), after subtracting one, has valuation at least
\(K-2j\) from \(Y_c/Y_s-1=O(w_*^K)\). Upon division by its
centre the nonconstant linear and quadratic variations are
bounded by \(K+B_0-2j\), \(K+2B_0-2j\). Terms from inverse
centre factors gain a further \(K\). Thus the low-degree
truncation through \(\lfloor m/2\rfloor\) specializes to the
identity since \(K+B_0>m\); its quadratic removal errors vanish
since \(2(K+B_0)>2m\). The ordinary upper digits give exactly
the differential of the two \(\chi'\) evaluations. All its
quadratic and higher variations vanish since \(K+2B_0>2m\).
Thus differentiating the two \(\chi'\)-terms gives the required stationary derivative even when the separate common changes of \(Y_c,Y_s\) are too shallow for the ordinary law.

More precisely, in the difference of logarithmic differentials
weighted by the upper digits we may use the full \(C'\).
Indeed the omitted coefficient \(f(Y)\) has pole at most
\(\lfloor m/2\rfloor\) in \(Y\). In
\[
 f(Y_c)\,d\log Y_c-f(Y_s)\,d\log Y_s
\]
the coefficient of \(d\log y\) has valuation at least
\(K-2\lfloor m/2\rfloor\), by the relative derivative bound on
\(Y_c/Y_s-1\) and the valuation two of both arguments. Pairing
with the variation of depth \(B_0\) therefore gives positive
valuation. This replacement is made on the difference.

The linear derivatives at the centre vanish. For \(w\)
this is the original odd stationary equality
\(d\log\theta=\gamma\,d\log b_0\) at ordinary precision, since
\(b_0/y=\gamma\). For \(y\) it is \(C+b_0/y+B/z_0=0\)
with differential \(dy/y=dB/B\). The exact matching of derivatives
for the relative character follows also by differentiating \eqref{rev-even-eq-49-3};
\(Y,z\) derivatives vanish separately by the two centre equations.
The leading \((b_0(w)+b'_0(w_*))/y\) is linear in \(1/y\)
exactly. All nonmixed \(w\) terms vanish since \(2A_0>r\),
and \(b_0(w)\) has odd leading degree. Hence the remaining
nonconstant phase on the special plane is a second nondegenerate
hyperbolic mixed term, with no pure square. We spell out why this computation on a moving chart gives a
direct summand of the original compact cohomology. Take the
finite-unit realizations on the tori, extending by zero. In
\eqref{rev-even-eq-49-4} we may replace \(E(z)\) by a sufficiently
long Laurent truncation \(E_N(z)\). Indeed \(B^2(E-E_N)\) then
has positive valuation throughout the chart. The resulting
physical map is \((z^{-2}+E_N(z))^{-1}\), since an
Artin--Schreier phase and its square agree. At zero it induces
the same pullback on the given local representations. To see
this, \(T_L'\ne0\) and Hensel's lemma identify this map with
\(T_L\) after an arbitrarily deep parameter change as \(N\)
increases. For this comparison take the desired wild block and
the irreducible auxiliary constituents. Their inertia images are
finite. On a common finite Galois extension killing those images,
send a primitive element to the unique nearby root of its perturbed
separable polynomial. The lift commutes with each automorphism
by uniqueness, writing the conjugates as polynomials in the
primitive element. Thus the parameter change fixes the finite
quotient and the Frobenius degree, which together determine the
Weil action modulo the inertia of this extension. We need no
finiteness assertion for inertia on extensions of the auxiliary
constituents.

After the radicial base change, first scale \(w,1/y\) affinely
about their fixed centres. Write \(x\) for the second scaled
coordinate. The centres \(Y_c,1/Z\) are Laurent series in the
new base uniformizer with polynomial coefficients in \(x\).
Indeed the relative input is a positive power of the uniformizer
times \(x\), and the normalized implicit equations have invertible
linear term. Translate \(Y,1/z\) by polynomial truncations of these
series, and scale by their \emph{fixed} central values at \(x=0\)
times the indicated powers. This is a triangular automorphism
of the generic affine four-space in \(w,1/y,Y,1/z\). In particular
there is no restriction of the generic integral to a small
neighbourhood. The relative scales differ from the moving ones
by units reducing to one. Take truncations so deep that the
relative errors exceed all phase poles and the products of
character Swans with their parameter valuations. Then the
additive errors have positive valuation and every coefficient
of the finite-unit correction has positive valuation. All
denominators after removal of leading powers are units along
the affine special fibre. These choices work over every
constant extension.

Compactify in the scaled coordinates by \((\mathbf P^1)^4\).
After removal of the central line let \(\mathcal K\) be the
nearby-cycle complex and \(j\) the affine special inclusion.
Smooth base change gives \(j^*\mathcal K=\mathcal L\), the
external product of the two hyperbolic sheaves computed above.
At any boundary point choose a coordinate with value infinity.
Translation of its partner by a free parameter divided by
this coordinate fixes that point, even if other coordinates
are infinite. As in Lemma~\ref{rev-odd-chart} this forces the
boundary stalk of \(Rj_*\mathcal L\) to vanish. Thus the composite
\[
 j_!\mathcal L\longrightarrow\mathcal K
                   \longrightarrow Rj_*\mathcal L
\]
is an isomorphism. Taking cohomology and using proper base
change splits off \(\overline{\mathbf Q}_\ell(-2)\) in
degree four, equivariantly for the Weil action.

The new central character in the inner \emph{inverse}
coordinate is
\[
 \theta'_0=\theta\,\chi_y/\chi'(Y_*)\AS
    [\gamma+(B-B'(Y_*))/z_0+B^2E(z_0)+\gamma'] .
\]
Its new original label \(\xi'_0=\theta'_0\AS(\gamma')\)
is ordinary with coefficient \(\gamma'\) for \(dY_*/Y_*\) on
\(U^{(r+1)/2}\). Indeed vary \(w_*\) and the four centres together
at depth \((r+1)/2\). In the reduced chart the estimates on the
scalar relative unit still hold: all changes in its two inputs
\(y,b'_0\) have at least that relative depth, and the low and
quadratic terms vanish as shown above. All effective AS error
poles are \(<r\), so only their first variations are allowed.
For the stationary graph the centre variations in
\(w,y,z,Y\) cancel by their four critical equations. The external
parameter contributes precisely \(db'_0/Y_*\); the ordinary
linear-unit differential is therefore \(\gamma' d\log b'_0\).
After the final \(\AS(\gamma')\) this is
\(\gamma' dY_*/Y_*\). Equivalently these differential statements
mean equality of the finite linear-unit sheaves under the indicated
relative deformations. For the passage back to a local character, put \(t=w_*\)
and substitute \(t\mapsto t(1+ct^j)\), \(c\in k\),
\(j\ge(r+1)/2\). Write \(\alpha\) for this parameter automorphism.
By functoriality of local reciprocity the pullback of the line
with character \(\theta'_0\) has character \(\theta'_0\circ\alpha^{-1}\).
Evaluating the quotient of the original line by its pullback
on \(\alpha(t)\) gives exactly \(\theta'_0(1+ct^j)\), independently
of any conductor bound on \(\theta'_0\). The variation just
computed is an Artin--Schreier sign, unchanged by inversion.
Its argument \(H=ct^j\gamma' t(d\log b'_0/dt)\) has valuation at
least \(j-r\). In the residue pairing we may replace
\(d\log\alpha(t)\) by \(dt/t\), since \(H\,d\log(1+ct^j)\)
has order at least \(2j-r>0\) relative to \(dt/t\). Thus
\[
 \theta'_0(1+ct^j)
   =\Psi\Res_t\bigl(ct^j\gamma'\,d\log b'_0\bigr).
\]
Terms lisse with trivial specialization contribute one on this
henselian trait. These units generate a dense subgroup of
\(U^{(r+1)/2}\), and products of increments have depth \(>r\).
Multiplication by \(\AS(\gamma')\) adds \(d\gamma'\) to the
differential by integration by parts. The coefficient
of the inverse character has pole \(r\) since the index
of \(b'_0\) is odd. Thus it is an odd original Fourier character
over the quadratic field defined by \(Y_*\) (degree two by
\(v_wY_*=2\)); this covers a purely inseparable field map too.

We now locate this line in the actual iterated transforms.
Write \(p:Y\mapsto B'(Y)\), \(f:w_*\mapsto b'_0(w_*)\)
for the tame maps of degrees \(d\) and \(j_0=|r-2|\).
Use raw local Fourier functors \(F_o,F_i\) for the outer and
inner forward steps and \(G_o,G_i\) for the corresponding
reverse steps. Each reverse step followed by its forward step
is the Tate twist \((-1)\) on the indicated slope category.
Write \(W\) for the restriction of the old wild block with both
forward kernels raw. To see the order of the operations, first
leave the last frequency \(b'\) free. In the forward transforms
use the square coordinates for the old variables, with coefficients
transported by the same radicial change. The outer phase at the
physical pullback is then
\[
 B^2(z^{-2}+E_N(z))\equiv B/z+B^2E_N(z)
                     \pmod{\{u^2-u\}} .
\]
This is an arithmetic Artin--Schreier isomorphism. Take extension
by zero from the tori and the open set where the physical map
takes values in the torus. The reverse kernels pair \(1/z\)
with \(B'(Y)\) and \(1/Y\) with \(b'\), with division by
\(\chi'(Y)\) between them. Composition with compact supports
and base change now give \eqref{rev-even-eq-49-4} on setting
\(b'=b'_0(w_*)\). This last operation is pullback of the generic
stalk along \(f\). Thus the formal series \(b'_0\) need only be defined on the
trait.

By the argument following Lemma~\ref{rev-odd-chart}, the initial
shift and the four kernel shifts identify degree four with
degree \(-1\) of the resulting perverse transform at the generic
point. The split inclusion of \(\theta'_0(-2)\) descends to
\(k((w_*))\): the dyadic extension is purely inseparable, hence
induces an isomorphism on absolute Galois groups preserving
Frobenius degree. Its source has break \(r\) on the original
\(w_*\)-trait. Before the last pullback by \(f\) only
break \(r/j_0\) can supply it, by tame scaling. For \(r>2\)
this is \(r/(r-2)>1\) at infinity, and for \(r=1\) it is
break one at zero. In either case the input of \(G_i\) must
have break \(r/2\) at infinity, by the two local slope formulas.
The tame summand of the outer forward transform stays tame
under restriction and has no inverse break \(>1\) at infinity.

For an integral globalization of the inner Fourier block at
\(r>2\), its output at the \(y\)-end is the sum of the original wild
germ and a tame germ \(P\) of rank \(r-2\). The old outer transform
of \(\chi P\) is wild too and must be removed. By additivity treat
each irreducible Frobenius orbit of \(P\) separately, as a tame
character \(\eta\) over its unramified residue extension. Pullback,
Fourier kernels, extension of constants and finite induction commute.
This auxiliary summand is the odd rank-two scalar-reference block for
\(\chi\eta\), with the same \(C\) and stationary maps as \eqref{rev-even-eq-49-3}.
By Section~\ref{rev-odd-as-descent}, after restriction its inverse character on the matched
\(Y\)-branch is exactly \(\chi'(Y)(\eta^\flat\circ Y_s^{-1})(Y)\),
including Frobenius: the AS corrections are identical and the old/new
normalizing signs depend only on \(d,k_{\rm orbit}\).

These signs also cancel for raw Fourier kernels. On the
matched branch division by \(\chi'\) leaves a tame germ.
On every other branch a nonidentity \(d\)-th root of unity
\(\zeta\) changes the top scalar coefficient by \(\zeta^{-m}\ne1\)
since \((m,d)=1\). The quotient has break \(m\), with inverse
slope \(m/(m-1)\) at infinity, distinct from \(r/(r-2)\)
because \(r<2m\). Neither the tame nor the break-\(m\)
quotient has break \(r/2\). After unramified induction the
same exclusions hold. Thus the nonzero two-plane line cannot have
come from this additional \emph{wild} outer summand. At \(r=1\) the
rank-two Kloosterman germ at physical infinity is entirely wild;
its ordinary finite-zero inverse is the wild rank-one input there.
A possible auxiliary tame germ from a chosen virtual model is
excluded by the slope alternatives just proved: at zero neither
its matched tame branch nor its positive-slope-\(>1\) nonmatched
branch has a positive finite-zero inverse. Finite physical punctures
of the rational globalization contribute only slopes \(\le1\)
in the inverse outer Fourier at infinity. Even if retained there,
these become slopes \(\le d=m-2\) on the tame \(Y\)-trait.
Division by \(\chi'\) therefore gives pure slope \(m\), excluded
at the next inverse step just as on a nonmatching branch.
Finite points of the inner physical line contribute at most
slope one at infinity and no wild germ at the finite zero end.
These exclusions give an actual map of Weil representations.
Indeed write \(\operatorname{pr}\) for break projection and apply
to the restricted outer germ \(M\) the exact functor
\[
 M\longmapsto f^*G_i\operatorname{pr}_{r/2}
    \bigl((\chi')^{-1}\otimes p^*G_o\operatorname{pr}_{>1}M\bigr).
\]
The finite-point terms of the outer forward transform still have
break at most one after restriction since \(h>1\). Those of the
two reverse transforms disappear at the projections just described,
including the projection to positive break at zero for \(r=1\).
The functor kills every constituent of the auxiliary outer block,
hence that entire block by exactness. The desired \(W\) comes from
the wild break summand of the inner forward germ, split off before
the outer transform. We can therefore retain the split inclusion
above with target given by \(W\), without semisimplifying it.
This gives
\[
 \theta'_0(-2)\longrightarrow
 f^*G_i\operatorname{pr}_{r/2}
        \bigl((\chi')^{-1}\otimes p^*G_o W\bigr).
\]
In particular no decomposition of the restriction of the desired
wild block into individually identified sheets is needed.
Apply finite induction adjunction for \(f\), then \(F_i\), and
cancel one common Tate twist. Compose with the inclusion of the
break summand and tensor by \(\chi'\). The resulting map has
target \(p^*G_oW\). Adjunction for \(p\), application of \(F_o\)
and cancellation of the remaining Tate twist give
\[
 F_o\,p_*\bigl(\chi'\otimes F_i f_*\theta'_0\bigr)
                         \longrightarrow W .
\]
Here the direct images are finite inductions. The maps remain
nonzero by the adjunction isomorphisms and the local Fourier
equivalences. In the last step the induced source has slope
\(m/d>1\), since \(r/2<m\), so \(F_o\) acts on the whole source.

The line of Swan \(r\) in
\(b'_0\) induces the odd rank-two Fourier germ of Lemma~\ref{lem:quadratic-fourier-normalization}, including
the Kloosterman normalization at \(r=1\). Its scalar
twist by \(\chi'\) induces irreducibly over the tame outer cover:
tame-conjugate branches have distinct top scalar digits and the
odd original germ retains irreducibility after odd tame splitting.
Its outer Fourier has rank \(2m-2d=4\) and is irreducible.
The nonzero map from it is injective and hence an isomorphism
since restriction preserves the rank four of \(W\).

The two hyperbolic Tate lines cancel the two
Fourier inversions. The raw Section~\ref{rev-section-A20} outer normalization has no
sign; the old and new odd automorphic normalizations coincide (same
\(r-2\), same residue field, same Fourier ends). Hence no new
unramified sign is inserted.

Finally multiply \(\xi'_0\) by the pullback of \(\chi'\)
through the new field and by \(\AS(\beta')\), as
required by Section~\ref{rev-section-A20}. The \(\chi'\)-terms cancel as complete sheaves.
At the centre \((B-B')/z_0=B^2z_0 E'(z_0)=\beta'-\beta\), and
\(B^2 E(z_0)=\beta^2 Q(z_0)\). The old \(\theta\AS(\gamma)\)
is \(\xi_0^\flat\) and the old \(\xi\) contains \(\AS(\beta)\).
This proves \eqref{rev-even-eq-49-eas}, including the original and scalar Frobenius lines.

In the check of the linear terms
from \eqref{rev-even-eq-49-3}, use the exact formal differential identities
\[
 dB'(Y_s)=dB,\quad C'(Y_s)dY_s/Y_s=C\,dy/y,\quad
 d\{B^2(E(z_s)+z_sE'(z_s))\}=0.
\]
The first uses that \(B^2 z_s^2 E'(z_s)\) is a square; the third
uses \(E''=0\) in this characteristic. Thus after multiplying the
finite-linear-unit differentials by their ordinary coefficients the
cancellations asserted at the centre follow by ordinary Laurent-series
algebra. They do not require differentiating a character sheaf.
\end{proof}

\subsubsection{Tame enlargement and descent at adjacent scalar depths}

\begin{lemma}[Coprime tame enlargement of the stationary data]
\label{rev-even-power-enlargement}
Arbitrarily large, pairwise coprime odd tame enlargements transport the critical field and the two lower data with the precisions needed for the scalar-leading quadratic period.
\end{lemma}
\begin{proof}
Assume the data \(m,d=m-2,r,\Delta=2m-r>0\), as in the preceding
AS proof, and take \(e=1+2^p\) with \(M=2^p\) sufficiently large
in terms of these fixed inputs and the chosen test. For the tame
extension \(F_e/F\), \(z^e=T\), the even source restricts to the
higher-even type of Section~\ref{rev-section-A20} with parameters \((em,er)\), up to an unramified sign. On its
stationary field \(L'=LF_e\) it has the original coefficient
\(\beta\) and the field character of Proposition~\ref{rev-even-simple-character} composed with \(N_{L'/L}\), up to
an unramified sign, with the new physical parameter arbitrarily
close to the \(z\) in the precise sense below. This statement
is about the Weil pullback and explicit field labels; it
requires no rank-four automorphic tame base change.

Put \(z_0^e=B/\beta\) in \(L'\), where \(z_0\) is the physical embedding. Let \(z_s\) be its nearby variant with
\(z_s^e=B/C\); here \(z_s/z_0=(1+\gamma/C)^{1/e}\) on the
principal branch. The field \(E'=E(z_s)\) is totally tamely
ramified of degree \(e\) over \(E\), since \(v_E(B/C)=2\)
and \(e\) is odd. Take \(V\) in it with \(y=aV^e\) for some
residue constant \(a\), by extracting the principal root after
adjusting a uniformizer's leading residue. The map \(E'\to L'\)
is the one fixed by the principal branch for \(z_s/z_0\).
Write \(V_*\) for the image of \(V\). Since \(v_L(B/\beta)=4\)
is coprime to \(e\), the extension \(L'/L\) is totally ramified
of degree \(e\). In particular \(L'=LE'\) and \(v_{L'}(V_*)=2\),
even if \(L/E\) is inseparable. Choose a uniformizer \(v_*\)
of \(L'\) with \(w=a_0v_*^e\) for \(a_0\in k^\times\), again
by extracting an \(e\)-th root of a principal unit. The functions
\[
       B'(V)=z_s C,\qquad b'_0(v_*)=V_*\gamma
\]
have respective odd poles \(em-2\), \(er-2\).
Also \(dB'/B'=dV/V\), since \(z_s^e=B/C\), \(B=\ell y^{-d}\).
The new scalar inverse is chosen to be \(\chi'=\chi\circ
N_{E'/E}\), of Swan \(em\) with ordinary coefficient \(C\)
for \(dV/V\), by tame trace-residue transitivity and the ordinary
strict-upper-half norm expansion. This is the pullback as a
local character sheaf in the substitution \(y=aV^e\), including
Frobenius. The lower odd input has inverse character
\(\theta\circ N_{L'/L}\), up to the normalization sign of Lemma~\ref{lem:even-rank-fourier-normalization}. Its
original label \((\theta\circ N_{L'/L})\AS(\gamma)\)
has ordinary coefficient \(\gamma\) for \(dV/V\). Indeed put
\(j=(er+1)/2\). On \(U_{L'}^j\) the terms of degree at least
two in the norm have old valuation at least
\(\lceil 2j/e\rceil>r\), and
\(\lceil j/e\rceil=(r+1)/2\). Thus the old ordinary law pulls
back by the trace-residue formula. Since \(y=aV_*^e\) and
\(e\) is odd,
\(d\log b'_0=d\log(V_*\gamma)=d\log(y\gamma)=d\log b_0\).
This proves the inverse differential assertion even for \(r=1\),
where the old frequency is at zero and the new one at infinity.
The change of Fourier end is verified by the chart below.

To put \(B'\) itself in the monomial convention one can set
\(B'=\ell'Y^{-(em-2)}\). Choose the residue constant in $Y$ so that $Y$ and $V$ have the same leading residue. Then \(Y/V\in1+\pp_{E'}^{Me}\): indeed in \(C=C_m y^{-m}
U(y)\), \(U(0)=1\), the only nonmonomial unit in \(B'\) is
\(U(y)^{(e-1)/e}\). Thus this change also preserves the claimed
ordinary precision and all lower character sheaves. Alternatively
do all tame inductions in the coordinate \(V\) using the displayed
formal tame map; \(dB'/B'=dV/V\) exactly. With the $V$-coordinate convention the new physical coordinate is
\begin{equation}
           z'=B'/\beta,
   \qquad z'/z_0=(1+\gamma/C)^{(1-e)/e}
                  \in1+\pp_{L'}^{Me\Delta}.                \label{rev-even-eq-52-t1}
\end{equation}
The change to the monomial convention, if made also in the lower
coefficient \(b'_0\), can cost at most the independent cutoff
\(2Me\) in \(L'\), which is again enough for all fixed input
precisions after taking \(p\) large.

Start with the double
forward kernel for \(W|_{F_e}\), whose phase is
\(\theta(w)\chi(y)\AS(b_0(w)/y+B(y)/z^e)\).
We use the inverse outer kernel at \(B'(Y)\), divide by \(\chi'(Y)\),
and take the inverse inner kernel at \(b'_0(v_*)\). The complete
phase includes
\begin{equation}
 \theta(w)\frac{\chi(y)}{\chi'(Y)}\AS
     [b_0(w)/y+B(y)/z^e-B'(Y)/z+b'_0(v_*)/Y].                       \label{rev-even-eq-52-t2}
\end{equation}
On the chart take the near branch \(y=a V^e\) for the common
coordinate \(V\), with \(V=V_*\) at the centre. It is an étale
change of the old local integration variable on the rescaled
affine chart, not an insertion of a covering degree in the
integral. Let
\[
  Y_c=V,\qquad u=b'_0(v_*)/(V C(aV^e)),\quad
                Z=z_s(V)/(1+u).
\]
All valuations now use \(v_*\). One has \(v(u)=e\Delta\) and
\(v(C)=-2em\). The uniform relative Taylor expansions (including
all common-coordinate divided derivatives) give
\begin{equation}
 B/Z^e-B'(V)/Z=C[(1+u)^e-(1+u)]
                    =O(v_*^{Me\Delta-2em}).                        \label{rev-even-eq-52-t3}
\end{equation}
The bound follows from \((1+u)^e=(1+u)(1+u^M)\); it is positive
for the chosen \(M\). It is also the linear coefficient in the
relative \(1/z\) variation since \(e\) is odd. The linear
coefficient in relative \(Y\) is exactly zero:
\(C+B'/Z+b'_0/V=0\), by the ordinary coefficient for
\(\chi'\), \(dB'/B'=dV/V\), and the choice of \(Z\).

Take independent transverse changes of \(Y\) and \(1/z\) about
these centres of dyadic depths \(A>em\) and \(2em-A>0\), with
\(M(2em-A)>2em\). Clear denominators radicially. The separate
quadratic (and higher) \(Y\) terms vanish by \(2A>2em\), and
ordinary evaluation of the scalar applies on this chart.
The first possible nonlinear \(z^{-e}\) term has relative degree
\(M\), so also vanishes. Only the product of the two variations
from \(-B'(Y)/z\) survives, with nonzero unit coefficient.
The special transverse plane is hyperbolic, uniformly over
\(w,V\). Its central sheaf has \(\chi(aV^e)=\chi'(V)\) exactly.
By \eqref{rev-even-eq-52-t3} its only additive terms left are
\(b_0(w)/(aV^e)+b'_0(v_*)/V\).

Take changes in \(w\) about \(w(v_*)\) of depth \(A_0>er/2\),
and in \(1/V\) of depth \(B_0=er-A_0>0\), with \(MB_0>er\).
Then the old ordinary variation is valid, and its linear
part cancels against \(b_0(w)/(aV^e)\), because \(b_0/y=\gamma\)
at the centre. The linear \(V\) coefficient cancels there
since \(b'_0/V=\gamma\) and \(e\) is odd. The old inner kernel
is linear in the relative \(1/V\) variable through every degree
less than \(M\), while the new inner kernel is exactly linear in
it. All pure \(w\)-quadratics vanish by \(2A_0>er\). The mixed
coefficient is nonzero: \(b_0\) has odd leading degree even when
\(r=1\) and its old Fourier end is zero. This gives a second
hyperbolic plane. At the centre the two equal \(\gamma\) terms
cancel and \eqref{rev-even-eq-52-t3} is trivial, leaving precisely the character
\(\theta(w(v_*))\). The two compact line factors are pure Tate
\((-2)\), canceled by the two inversions. There is no midpoint
Gauss or unresolved unit root in this chart.

For the split injection of Proposition~\ref{rev-even-as-restriction}
keep \(1/y\), not a global \(e\)-th root, as the second
affine coordinate. The relative changes in \(1/y\) and in
\(1/V\) have identical linear term and their difference begins
in degree \(M\), so the special phase is unchanged. The moving
centres \(V,1/Z\) again admit polynomial truncations in this
scaled coordinate. For the new outer induction use the monomial
coordinate described above. Its relative correction has depth
at least \(2Me\) in \(v_*\), greater than \(2em\), so the
finite-unit evaluations and the special phase agree with those
computed in \(V\). The same triangular compactification thus
splits off the asserted Tate line.
Put \(d'=em-2\). The final inverse frequency is now at
infinity, even for \(r=1\), and requires break \(er/2\)
before the inner inversion. Separate the two possible sources
of finite-point contributions at the outer step. Finite points
in the inverse transform give slopes at most one, hence at most
\(d'\) after tame pullback and exactly \(em\) after scalar division.
A slope at most one from the \emph{old forward} transform can
grow to \(x\le e\) under restriction. Only \(x>1\) can enter
the high inverse part. It then gives, before scalar division,
\[
 d'\frac{x}{x-1}\ \ge\ (em-2)\frac{e}{e-1}
                    \ >\ em
\]
since \(m>2\). This break is unchanged by division. Both bounds
exclude \(er/2\).

In the old inner transform the finite-unit realization pushed
along the monomial \(b_0\) is lisse on the torus, so the only
finite contribution is from zero. For \(r=1\) it gives the
rank-two wild germ itself. For \(r>2\) it gives the tame
complement. Take a tame constituent \(\eta\) over its residue
extension. For \(\chi\eta\) the first transverse plane with
\(b'_0=0\) and \(Z=z_s\) gives the line
\((\chi\eta)\circ N_{E'/E}\) with one Tate twist. The bounds
above exclude all other contributions to its slope \(em\).
By adjunction its induction maps nontrivially to the outer
inverse of the restricted scalar block, with the Tate twist
on the source. Both have rank \(d'\): the restricted block has
rank two and break \(em/2\). The induced slope \(em/d'\)
has reduced denominator \(d'\), so this map is an isomorphism.
After division by \(\chi'\) the matched branch is tame, and
every other branch has break \(em\) since \((em,d')=1\).
Neither gives \(er/2\). By the exact projections and adjunctions
of Proposition~\ref{rev-even-as-restriction}, now with final tame
degree \(er-2\), the four-variable line therefore gives a nonzero
map from the new candidate to the old restricted wild block.
Both have rank four since \(2em-2d'=4\).

The new wild germ is irreducible by the odd rank-two Fourier correspondence of Lemma~\ref{lem:quadratic-fourier-normalization} and the mutually distinct leading scalar digits on
the tame outer sheets. The restricted old block remains inertia-
irreducible because its rank-four irreducible inertia stays
irreducible on wild inertia (the orbit quotient has odd order
and divides four). Hence this is equality up to the relative
unramified normalization sign of the inner odd Fourier block.
Both ranks and all character centres are determined without any
rank-four tame compatibility assumption. The field character in Proposition~\ref{rev-even-simple-character}
\(\xi'_0(\chi'\circ N)\AS(\beta)\) equals
\(\xi\circ N_{L'/L}\) up to that sign by transitivity, because
\(\beta\) and \(\gamma\) on the pulled-back fields are unchanged.
\end{proof}

\begin{proposition}[Descent for the adjacent scalar depths]
\label{rev-even-scalar-descent}
Every scalar-dominant twist of a ramified quadratic test has the predicted local factor, including the two odd depths adjacent to the half-integral break.
\end{proposition}
\begin{proof}
Use the multiplication algebra \(L\otimes_F L_2\) with norms
\(N_1,N_2,N\) to \(L,L_2,F\). Put
\(P=\beta+\gamma_2+d_\eta\) for a scalar \(\eta\) of Swan
greater than \(b_2=n/2\) and ordinary coefficient \(d_\eta\).
In both ranges of \eqref{rev-even-eq-31-1} the predicted central
value at the logarithmic differential is
\[
       [\xi(N_1P)\zeta_2(N_2P)\eta(NP)]^{-1}.
\]
For the upper range insert the rank-two scalar formula into
\eqref{rev-even-eq-31-1}. The extra multiplier is
\([\eps(\eta)\eta(d_\eta)]^8=1\). Indeed, the additive
phase has order at most two. At an even scalar Swan the
normalized quadratic sum at the middle depth has eighth
power one. Squaring it and summing over translates selects
the unique characteristic vector of its nondegenerate polar
pairing, at which the quadratic refinement has fourth power one.

For the descent we can use the absolute-trace character.
Indeed if \(\Psi(x)=\Psi_{\rm abs}(\kappa x)\), multiply
\(C,\gamma,\beta,\gamma_2,d_\eta\) and all the corresponding
Fourier frequencies by \(\kappa\). This preserves \(T=B(y)/\beta\)
and the inner parameter \(y=b_0/\gamma\), both Fourier kernels
and the field characters. The displayed value is multiplied by
\[
             \xi(\kappa)^{-2}\zeta_2(\kappa)^{-4}
                              \eta(\kappa)^{-8},
\]
exactly the inverse determinant of the tensor at \(\kappa\)
by Lemma~\ref{rev-even-determinant-gj} and rank-two compatibility.
Thus the change agrees with passage from \(\Psi\) to
\(\Psi_{\rm abs}\) on the Weil side before any restriction.

We first treat odd \(h\) with \(h-1>\max(\alpha,b_2)\) and
\(n\ge3\). Choose a quadratic Artin--Schreier character
\(\chi_A\) with the top digit of the given scalar \(\mu\)
and with \(\chi_A(T)=1\), possible since \(h\) is odd.
Over each of two sufficiently large coprime odd constant
extensions take \(N_0>h\) finite-order directions of Swan
\(h-1\) with leading residues independent over \(\mathbb F_2\)
modulo the span of the digit of \(\mu/\chi_A\) at that depth.
For each nonempty subset the corresponding translate \(\eta\)
of \(\mu/\chi_A\) has exact even Swan \(h-1\). Put
\(c_A=1/D_Q^2\) as in \eqref{rev-odd-eq-as-coefficients}.
If \(d_i T^{1-h}\) are the ordinary coefficients of the
directions, use on a nonempty subset \(S\)
\[
       d_\eta=d_\mu-c_A+\sum_{i\in S}d_iT^{1-h}.
\]
Indeed the strict ordinary groups at \(h-1\) and \(h\)
are both \(U^{(h+1)/2}\), and the leading term at \(h\)
has cancelled. Hence \(d_\eta+c_A\) is exactly the coefficient
of the translated top character used in the alternating product.
The restriction of \(\eta\)
by norm to the quadratic field of \(\chi_A\) has the same
Swan by \eqref{eq:quadratic-as-scalar-pullback}. Both are
strictly dominant, so Proposition~\ref{rev-even-balanced-scalar}
applies on both fields.

For clarity, in the induction calculation retain the factor
\(\eps(\eta)^8\) and write the scalar argument as \(NP/d_\eta^8\).
This is the expression \(\mathcal E_F(\eta)\) used in
\eqref{rev-odd-eq-as-induction}. The proof of that identity
applies to the present fields. The two changes of coefficients
and complete labels are \eqref{rev-even-eq-49-eas} and
\eqref{eq:quadratic-as-restricted}. Their ranks are four and
two. In the notation of \eqref{rev-odd-eq-as-coefficients},
the determinant corrections on \(cD^2\) are trivial because
this unit has depth at least \(h\), strictly above both original
breaks. The separate residue terms occur with multiplicities
two, four and eight and vanish in characteristic two. All
centres in the induction identity are invertible because the
two scalar Swans are strictly dominant. The even valuations of
the quartic arguments make the choice of extension sign
immaterial. Thus division by the known factor for \(\eta\)
gives the factor for \(\chi_A\eta\), even if the original
leading residues coincide.

The arithmetic alternating product for these translates of
\(\mu\) is one by \eqref{rev-odd-eq-5-1} applied on each
constituent of the tensor twisted by \(\mu\), all of break
\(h\). In the displayed norm expression the increments have
relative depth at least one in the physical valuation. By
\eqref{rev-odd-eq-5-2} the fixed characters see depth at least
\(N_0\) and the directions depth at least \(N_0-1\), also
after taking norms. Thus the analytic alternating product is
one as well. This proves equality at the empty subset and
odd coprime descent gives equality over the original field.

For the remaining
odd scalar \(h>n/2\) in \eqref{rev-even-eq-31-1}, use the tame degree \(e\) of Lemma~\ref{rev-even-power-enlargement}. Here \(n\ge3\),
the Swan-one tests already following by strict determinant stability.
Section~\ref{rev-section-B19} gives the tame pullback of the minimal quadratic test:
its old quadratic field is replaced by its compositum, the coefficient
remains \(\gamma_2\), the physical map is the \(e\)-th root,
and the test label is pulled by norm up to an unramified sign.
Tame pullback of \(\mu\) has Swan \(eh\) and coefficient \(c(T)\)
for \(dz/z\), by the norm on the strict upper half. Write
\(\alpha'=e\alpha, b'_2=en/2,h'=eh\). If \(h<\alpha\), then
\(h'+1<\alpha'\) for sufficiently large \(e\), and the proved low
interpolation with directions of even Swan \(h'+1\) gives the factor
over the tame extension.

If \(h>\alpha\), then \(h'-1>\max(\alpha',b'_2)\) for large
\(e\). We apply the preceding even-direction interpolation with
\((h',\alpha',b'_2)\) over two sufficiently large coprime odd
constant extensions. After removal of the top quadratic of Swan
\(h'\), its nonempty vertices have remainder of exact even Swan
\(h'-1\), dominant over both original sources.
Equation \eqref{rev-odd-eq-as-induction}, with the \eqref{rev-even-eq-49-eas}
and Section~\ref{rev-odd-as-descent} pullbacks and the known even factors over both fields,
proves these vertices, including every positive equal-leading
collision: no old minimally twisted factor is divided out.
Both alternating products are one by \eqref{rev-odd-eq-5-1}--\eqref{rev-odd-eq-5-2} since the
dominant Swan exceeds the fixed directions. The scalar Gauss is
kept in \eqref{rev-odd-eq-as-induction}. Odd coprime residue descent as in Section~\ref{rev-odd-variation} completes
the comparison over the tame extension for arbitrary scalar refinements.

After the tame extension \(F_e/F\), the value of the right-hand side of
\eqref{rev-even-eq-31-1} is the \(e\)-th power of its value over \(F\).
Indeed, at \(dT/T\), for any positive scalar with ordinary coefficient \(c\), the centred Tate
identity gives \([\eps(\mu)\mu(c)]^8=1\); in even Swan this
uses the eighth power of the possibly nonreal quadratic
Gauss computed at the start of this proof. Thus both physical lines of \eqref{rev-even-eq-31-1}, after
the rank-two GJ formula if the scalar is upper, can be written as
\([\xi(N_1P)\zeta_2(N_2P)\mu(NP)]^{-1}\) for
\(P=\beta+\gamma_2+c(T)\) in the two-field multiplication algebra.
This also follows by combining the two endpoint norms in \eqref{rev-even-eq-31-1}.
The fields of quartic and quadratic degrees are disjoint in degree
from the odd extension; replacing each by its compositum with
\(F_e\) gives the same multiplication determinants as the old
polynomials at the original coefficients, extended by scalars.
If the physical map were \(z_0\), every fixed character value
would therefore be raised to \(e\) by its tame norm. The possible
unramified signs on the two labels die on their even-valued
arguments: the valuations are \(-8e\max(\alpha,h)\) in both type
fields. The positive tensor Swan \(8e\max(\alpha,h)\) is also
even, so the choice of unramified sign on the raw Weil factors
has no effect.

To justify replacement of \(z'\) by \(z_0\) in these numerical
statements use \eqref{rev-even-eq-52-t1}, with \(R=Me\min(\Delta,2)\) in \(L'\);
all fixed character conductors after restriction are \(O(e)\).
In every Laurent coefficient \(f\) of the test polynomial,
\(f(z')-f(z_0)\) has relative valuation at least \(R\). Its
monic terms in \(g_D(\beta)\) have poles at most
\(2e\max(\alpha,h)\) physically and the total has this exact
pole because \(h\ne\alpha\) and \(h>n/2\). Hence the normalized
first endpoint error has depth at least \(R\) in the quartic
valuation.

For the other endpoint choose a common valuation
basis of \(L'\) over the two physical Laurent fields, with four
consecutive valuations. The coefficient transport \(\Phi\) taking
\(\sum a_i(z_0)e_i\) to \(\sum a_i(z')e_i\) differs from the
identity by a map raising every lattice valuation by \(R\), as in
Section~\ref{rev-section-A20}; so does its inverse. Conjugating multiplication by \(\beta\)
changes it by an operator of depth at least \(v_{L'}\beta+R\).
Over the physical quadratic test field, use the same lattice
weights scaled to its extended value group. In \(M_\beta+D\)
the deeper-pole term is invertible with inverse lattice depth
exactly its opposite, while the other has strictly smaller pole.
The geometric series hence gives the corresponding inverse
bound also for the sum. The normalized determinant perturbation
in \(f_\beta(D)\) has physical depth at least \(R/4\). The same
statement passes to the scalar resultant by the quadratic norm,
with inseparable multiplicities if present. Taking \(M\) large
makes all these relative units invisible to their characters.
This proves the numerical \(e\)-th power for both dominances.

For the Weil value, tame induction and determinant stability give
exactly the same \(e\)-th power. The odd totally tame permutation
has unramified sign determinant (inertia is an odd cycle); the
critical valuation of the positive pure tensor is even, since its
logarithmic Swan is \(8\max(h,\alpha)\). Thus its factor against
the permutation equals its own factor to power \(e\). The tame
induction constant at the logarithmic differential is a sign by
the proof of Lemma~\ref{lem:even-rank-fourier-normalization}, and its eighth power is one. No assumption about tame roots
of unity in the residue field enters. Finally take \(e_1=1+2^p\)
and \(e_2=1+2^{2p}\) for a common sufficiently large \(p\).
They are coprime: any common divisor divides two. The discrepancy over the original field has both powers one and equals one. This proves the
comparison for all scalar-leading ramified quadratic tests on
the fixed higher even source, including both adjacent ranges.

One may impose the Section~\ref{rev-section-A20} monomial convention \emph{exactly} in \eqref{rev-even-eq-52-t2}.
Let \(Y_s(V)\) be the monomializing coordinate characterized by
\(Y_s(V)/V\in1+\pp_{E'}^{Me}\). We use the centre \(Y_c=Y_s(V)\), set
\(b'_0=Y_s(V_*)\gamma\), and in the transverse equations replace
\(b'_0/V\) by \(b'_0/Y_s(V)\). Then \(C\) is still the exact
ordinary differential coefficient since \(dY_s/Y_s=dV/V\), and
\(\chi'(Y_s(V))=\chi(aV^e)\) as complete sheaves by defining
\(\chi'\) on the same field \(E'\). Equation \eqref{rev-even-eq-52-t3} is unchanged.
In the inner common chart the only extra quadratic or higher
terms could come from \(b'_0/Y_s(V)-b'_0/V\); their pole is
strictly negative in the sense of valuation poles, since its
valuation is at least \(2Me-er>0\). Its Taylor terms share the
bound. At the centre \(b'_0/Y_s(V_*)=\gamma\) exactly, so the
new ordinary coefficient in the inner field is exactly \(\gamma\),
the upper coefficient exactly \(\beta=C+\gamma\), and the physical
field map still exactly \(B'/\beta\). This removes even a
finite-character continuity identification when monomializing.
\end{proof}

\subsection{Recovery of the rank-two input}
\label{rev-even-higher-inverse}

The factor comparisons identify the quartic output attached to fixed Weil input data by the local converse theorem. To construct an inverse on isomorphism classes one must also show that a single extended quartic type recovers the same lower Weil input through every choice of defining coefficient.

\subsubsection{Changes in the decomposition and in the field label}

\begin{lemma}[Changes in the minimizing decomposition]
\label{rev-even-representative}
At a fixed embedded field and quartic coefficient, the compact type obtained from Section~\ref{rev-section-A20} is independent of the minimizing decomposition and the maximizing quadratic polynomial. Replacing an ordinary representative inside that field gives the same compact type.
\end{lemma}
\begin{proof}
\proofstep{1}{The simple character}
Retain the notation of Section~\ref{rev-section-A20}, with
\(m,r\) odd, \(j=(r+1)/2\le m\), \(\Delta=2m-r\).
Write the same input as \(\chi\tau_0=\chi'\tau'_0\), with
\(\tau'_0=\tau_0\alpha\), \(\chi'=\chi\alpha^{-1}\).
Indeed \(h=\Sw_E\alpha\le j-1\), since a scalar of break
greater than \(r/2\) raises the break, and equality is impossible.
Take an ordinary coefficient \(c\) of \(\alpha\) for
\(du/u=db/b\), taking \(c=0\) for tame \(\alpha\). Use
\[
 \gamma'=\gamma+c,\qquad C'=C-c,\qquad
 \xi'_0=\xi_0(\alpha\circ N_{L/E}).
\]
On \(1+P_B^j\) the determinant of the increment has depth
at least \(j>h\) in \(E\), and its trace has depth at least
\(\lceil j/2\rceil>h/2\). Thus the twist has the indicated
ordinary coefficient, also on intersection with the field.
On \(U_E^{(m+1)/2}\) the two scalar coefficients add as well.
The data \(\beta,T,F,L\) and
\(\xi=\xi_0(\chi\circ N_{L/E})\AS_L(\beta)\) are unchanged.

Write \(T'_0=b/C'\) and \(w=2(m-h)\), using infinite relative precision when \(c=0\). The ratio \(T'_0/T_0\) is in \(U_L^w\). Fix the same underlying chain basis \((1,\varpi_L,u,\varpi_Lu)\) for both coefficient substitutions \(\Phi,\Phi'\). As additive maps on the underlying field, \(\Phi'-\Phi\) and their inverse difference raise every valuation by at least \(w\). For example an expansion with coefficients \(f_i(T_0)\) differs from \(\sum f_i(T'_0)e_i\) in degree at least \(w\) beyond its valuation, term by term also for negative exponents; applying \(\Phi'\) identifies \(\sum f_i(T'_0)e_i\) with the \(\Phi\)-image of the expansion in \(T_0\). Changing the two inputs or taking inverses preserves the estimate. The estimate compares \(\Phi\) and \(\Phi'\) on the fixed chain basis and does not postulate an \(F\)-linear automorphism between the two coefficient fields.

For an abstract \(E\)-linear \(B\in P_B^j\), its two \(F\)-linear transports \(B_1=\Phi B\Phi^{-1}\), \(B_2=\Phi'B(\Phi')^{-1}\) therefore differ in \(P^{j+w}\). Here \(j+w\ge m+1\) and \(2j+w\ge2m+2\). The groups \(H^1=U_L^1(1+P_{B,\mathrm{phys}}^j)(1+P^{m+1})\) and \(J^1=U_L^1(1+P_{B,\mathrm{phys}}^j)(1+P^m)\) from Section~\ref{rev-section-A20} coincide for these transports. The prescribed character is already the same on the field and on \(1+P^{m+1}\). To check the remaining group, write \(1+B_1=(1+(B_1-B_2)(1+B_2)^{-1})(1+B_2)\) in the second realization. The relative factor is ordinary; removing \((1+B_2)^{-1}-1\) from its trace against \(\beta\) costs grade \(2j+w-2m>0\). Its \(\beta\)-trace then exactly cancels the difference between the \(\beta\) parts of the two recursive terms. After transporting the two old centralizer traces to \(E\), the resulting quotient of character values is
\[
 (\alpha^{-1}\AS_{E,\Psi}(c))(\det_E(1+B))\,\Psi\Res_E\tr_E B\,(C'd\log T'_0-Cd\log T_0).
\]
Signs of additive terms can be reversed in characteristic two. The displayed differential equals \(c\,du/u+dc\), by \(T_0=b/C,T'_0=b/C'\). In the inherited period-two chain, \(t=\tr_E B\) has depth \(\ge\lceil j/2\rceil\) and \(\det_E B\) has depth \(\ge j\). Hence the determinant character in the quotient is exactly \(\Psi\Res_E(t c\,du/u+t\,dc)\): the determinant quadratic term is beyond Swan \(h\), and \(2v_E(t)>h\) makes all nonlinear Artin--Schreier logarithm terms invisible. The quotient equals one. This proves equality of the simple characters, and uniqueness of the Heisenberg representation identifies their actions on the common \(J^1\).

\proofstep{2}{The odd valuation class}
We give the comparison on the Heisenberg space explicitly.
Fix a chain origin. In \(P^m/P^{m+1}\) take the arrows from
odd to even grades. These are exactly the upper arrows in
the basis \((1,X,b_0,Xb_0)\), of weights \(0,2,\Delta,\Delta+2\).
For any lift \(Y\) of such an arrow the weight vector is fixed by
\[
       S_\beta(Y)=\psi_F(-\tr_F(\beta Y))\Lambda(1+Y).
\]
By Lemma~\ref{rev-even-standard-uniformizer} these operators
depend only on the grade, and their common fixed space is a
line. In fact the upper arrows modulo their one-dimensional
radical intersection are a maximal isotropic line in the
Heisenberg quotient. Thus after identifying the \(J^1\)-actions
the weight line is unchanged even for coefficients differing by
\(P^{1-m}\), since \(P^{1-m}P^m\subset P^1\).

For a unit vector \(v\) on this line write \(M_z\) for the
physical field action and put
\[
 \lambda(z)=q^{\epsilon(z)/2}
          \langle\Lambda(M_z)v,v\rangle,\qquad
 \epsilon(z)=v_L(z)\bmod 2\ \in\{0,1\}.
\]
This is a character on the whole field group. Even valuations
act by scalars, and for one odd element the normalized
coefficient squares to the scalar on its square by
Lemma~\ref{rev-even-standard-uniformizer}. These two facts
give the assertion on both cosets, without a unitarity assumption
on the field action.

In particular suppose two realizations have the same \(J^1\)
action and weight line. For \(z_i\) of the same valuation with
\(g=M_{z_1}M_{z_2}^{-1}\in H^1\), agreement on these operators,
in the sense \(\Lambda_1(M_{z_1})=\theta(g)\Lambda_2(M_{z_2})\),
is equivalent to
\begin{equation}\label{eq:even-oriented-ratio}
             \lambda_1(z_1)/\lambda_2(z_2)=\theta(g).
\end{equation}
Indeed the two operators implement the same conjugation on
the irreducible \(J^1\)-action after inserting \(g\), so differ
only by a scalar. Their indicated coefficients are nonzero.
If the common inducing group is generated by \(J^1\) and the
field, it suffices to check generators modulo \(J^1\).

Here \(X=bT^{(m-1)/2}\) is fixed. For \(x_0=bT_0^{(m-1)/2}\)
write its Eisenstein equation with coefficients \(p(T_0),n(T_0)\),
\(n(T_0)=n_1T_0+\cdots\). By the calculation of
Proposition~\ref{rev-even-quartic-field},
\[
 b_0=(X^2+p(T)X+n(T))/T
       \equiv n_1(T-T_0)/T\pmod{\pp_L^{\Delta+1}} .
\]
The second approximant gives the same leading term, since
\(T'_0/T_0-1\) has depth at least \(w\ge\Delta+1\) and
\(n_1\) is the residue of \(x_0^2/T_0\). More generally the
difference of two maximizing residuals lies in \(F+FX\) and
has depth at least \(\Delta\). The two summands have distinct
even valuation classes modulo four, so the depth is at least
\(\Delta+1\). Thus \(b'_0/b_0\in U_L^1\) acts by its prescribed
scalar. Both prescriptions
\(\lambda=\xi\unr_L(-\delta_d)\) satisfy
\eqref{eq:even-oriented-ratio} on these odd elements. Together
with the common even action this determines the same extension,
since \(\Delta\) is odd. This also covers unramified \(\alpha\).

\proofstep{3}{The converse at a fixed coefficient}
For an arbitrary given extended type take \(\lambda\) from
step~2 and extend the recovered lower field character by
\begin{equation}\label{eq:even-lower-full-label}
 \xi_0(z)=\frac{\lambda(z)}
 {\unr_L(-\delta_d)(z)\,\AS_L(\beta)(z)\,\chi(N_{L/E}z)}
                  \qquad(z\in L^\times).
\end{equation}
Its restriction to \(U_L^j\) is \eqref{rev-even-eq-7-star}.
It therefore glues to the ordinary rank-two character on
\(1+P_B^j\), which is invariant under \(L^\times\) because
\(\gamma\) commutes with \(L\). This recovers the uniformizer
value from the given operator before any comparison of factors.

Fix \(\beta,T\)
and the tame root \(u\) of \(b=T\beta\) fixed in Section~\ref{rev-section-A20}, and consider two
maximizing backward polynomials for the same type. The
underlying dual field \(E=k((u))\subset L\) is common to both.
The two transports from the physical splitting to the abstract
\(E\)-space each differ from the identity by operators raising
every grade by \(\Delta=2m-r\), by the backward calculation
with the respective type bases. For \(B\in\frP_B^j\)
their transports differ by degree \(j+\Delta\ge m+1\), and
\(2j+\Delta=2m+1\). These bounds show that the two transports define the same groups \(H^1,J^1\) and the same ordinary character even when the backward splitting bases differ. Since \(C'-C=c\in E\) and
\(\gamma'=\beta-C'\), \(\gamma=\beta-C\) have odd \(L\)-valuation
\(-r\), one has \(v_E(c)\ge1-j\). Equality of their simple characters gives, with \(\alpha=\chi/\chi'\),
\[
 \alpha(\det_E(1+B))=
 \AS(c)(\det_E(1+B))
 \Psi\Res_E\!\left((\tr_E B)
                      (c\,d\log b+dc)\right)
 =\psi_E(c\,\tr_E B).
\]
Taking a single diagonal entry gives this ordinary action on
\(U_E^{\lceil j/2\rceil}\), in particular
\(\Sw\alpha\le j-1\).

The two rank-two groups
\(L^\times(1+\frP_B^j)\) are identical. The last display
makes \(\gamma'=\gamma+c\) its twisted ordinary coefficient.
Step~2 and \eqref{eq:even-lower-full-label} give on all
\(L^\times\), including the uniformizer,
\(\xi'_0=\xi_0(\alpha\circ N_{L/E})\).
Consequently the recovered rank-two input is the same.
This proves inverse invariance under a change of maximizing
polynomial at fixed \(\beta\) and fixed tame trait.
An unramified scalar twist commutes with both the quartic Fourier transform and the recovery map. Exact Fourier transformation commutes with
a constant rank-one twist, and the corresponding unramified
rank-two input twist changes only the field label. On
\(L^\times\), its norm-pulled character from \(E\) is exactly
the norm pullback from \(F\), since both extensions have residue
degree one. The finite Heisenberg weight keeps its prescribed
orientation and the compact type acquires the same determinant twist.

\proofstep{4}{Changes of ordinary representative}
Fix the tame trait of Section~\ref{rev-section-A20}, \(E=k((u))\), \(b=b_0u^{-d}\), embedded quadratic field \(L/E\), the rank-two field character \(\xi_0\), and the scalar character \(\chi\). Choose any two ordinary matrix representatives of the same rank-two type and the same scalar ordinary character \((\gamma,C),(\gamma',C')\) of these data in this field. Thus \(v_L(\gamma'-\gamma)\ge1-j\), \(v_E(C'-C)\ge(1-m)/2\), \(j=(r+1)/2\le m\). The rank-two group \(L^\times(1+P_B^j)\) and its character are the same (the ordinary coefficients may be compared by the trace-pairing; the assertion concerns representatives of that fixed type). Then the quartic types relative to \(T=b/\beta,T'=b/\beta'\) are isomorphic under the natural trait-variable identification, including their even-level Heisenberg and odd-uniformizer actions.

Separate the change into first varying \(\gamma\), then \(C\). In either step let \(c=\beta'-\beta\), \(w=2m+v_L(c)\ge m+1\), with the identity case omitted. Fix the same chain basis \(e=(1,\varpi_L,u,\varpi_L u)\) in all coordinate substitutions. Let \(I\) carry \(\sum f_i(T)e_i\) into \(\sum f_i(T')e_i\); it is semilinear for the indicated trait isomorphism. Put \(h=T'/T-1=c/\beta'\), and denote coefficientwise \(T\partial_T\) in this basis by \(D_T\). The binomial expansion over the complete field yields \(I=1+M_h D_T+O(P^{2w})\) on filtered additive maps. The inverse has the same first variation; \(D_T\) preserves every chain ideal. Hence for a multiplication matrix
\[
 I^{-1}M_z I=M_z+M_h[D_T,M_z]+O(P^{v_L(z)+2w}),
\]
where \([D_T,M_z]=T\partial_T M_z\) entrywise. In particular, writing \(\bar\beta'=I^{-1}M_{\beta'}I\), the identity \(T'\beta'=b=T\beta\) gives
\[
  \bar\beta'-\beta=T^{-1}M_h[D_T,M_b]+O(P^{-2m+2w})\in P^{-2m+w}.
\]
Thus transport compares the same chain radical and \(H^1,J^1,J\) groups: field multipliers differ relatively in \(P^w\). For the split centralizer use the transport maps \(\Phi,\Phi'\) of Lemma~\ref{rev-even-derived-coefficient} (with the two pairs of old and new traits). The exact map \(I_0=(\Phi')^{-1}I\Phi\) is the same coefficient substitution from \(T_0=b/C\) to \(T'_0=b/C'\) in the common basis. It is the identity for a change of \(\gamma\) and raises the difference by \(w\) for a change of \(C\). The transports of \(B\in P_B^j\) thus differ by degree at least \(j+w\), beyond the ordinary group.

On every field element \(z\) the relative ordinary value of \((I^{-1}M_z I)M_z^{-1}\) is exactly
\(\AS_L(c)(z)\). Indeed its exponent is, after the just proved first variation,
\(\Res_F\tr(M_{c/z}\,dM_z)=\Res_L c\,d\log z\), since \(\beta
h=c+O(P^{-2m+2w})\). All second variations have positive trace degree. Since \(2w>2m\), replacing \(\beta\) by \(\bar\beta'\) leaves the first-variation trace formula valid on the ordinary subgroup. This cancels the exact
change \(\xi'/\xi=\AS_L(c)\), including on nonunits.

Here \eqref{eq:matrix-residue-totally-ramified} applies for
every separability degree. For split centralizer matrices apply
it entrywise in the fixed basis \((1,\varpi_L)\) over \(E\).

For a change of \(\gamma\) alone \(\bar\beta'-\beta\) has degree at least \(1-j\), the two \(B\)-transports are exactly matched by \(I\), and their recursive values agree on \(1+P_B^j\). The ordinary values on \(1+P^{m+1}\) also agree for either kind of change. It remains to check the nonlinear determinant phase on the centralizer when \(c=C'-C\) is an arbitrary permitted scalar change.

Fix abstract \(B\in P_B^j\), \(B_1=\Phi B\Phi^{-1}\) in the old physical coordinates, and \(B_2=I^{-1}\Phi' B(\Phi')^{-1}I\) in those same coordinates.  On \(1+B_1\), compare the old recursive value with the transported new value by factoring \(1+B_1=(1+(B_1-B_2)(1+B_2)^{-1})(1+B_2)\). The relative factor is ordinary. The two true-coefficient parts remaining in the resulting trace difference are therefore
\[
 \tr((\bar\beta'-\beta)B_1)
       +\tr(\bar\beta'(B_2-B_1)B_2(1+B_2)^{-1}).
\]
Taking the residue of the first term against \(dT/T\) gives
\(\Res_E c\tr_E(B)\,d\log b\) to the accuracy of the character. To verify this, use the first variation of \(\bar\beta'\) and transport by \(\Phi\) to \(T_0\) so \(D_T\) goes exactly to \(D_0=T_0\partial_{T_0}\). Replacing \(\Phi^{-1}M_b\Phi\) by \(M_b\) costs relative degree \(\Delta=2m-r\), also after \(D_0\); replacing the transported \(M_h\) by \(M_{c/C}\) costs relative degree at least \(\min(\Delta,w)\). Both errors after multiplying by \(B\) have positive trace degree, since \(v_Lc+j+\Delta\ge2\) and \(v_Lc+j+w>0\). Now \((c/C)/T_0=c/b\) and the trace-residue identity for \(dM_b\) gives the assertion on every diagonal block.

For the second term observe
\[
 \Phi^{-1}(B_2-B_1)\Phi=I_0^{-1}B I_0-B
   =M_{h_0}[D_0,B]+O(P^{j+2w}),\qquad h_0=T'_0/T_0-1=c/C'.
\]
Here \(B\) commutes with the scalar \(h_0\in E\), so the commutator formula in the preceding display gives the same first derivative. We may replace \(\Phi^{-1}\bar\beta'\Phi\) by \(M_C\), since the difference has degree at least \(-2m+\min(w,\Delta)\), and replace the transported \(B_2(1+B_2)^{-1}\) by \(B(1+B)^{-1}\) with error of degree \(\ge j+w\). The errors are invisible because their trace degrees are positive by the bounds in the preceding sentence and \(2w>2m\). The remaining residue is therefore
\[
 \Res_E c\,\tr_E((dB)B(1+B)^{-1})
   =\Res_E(c\,d\tr_E B+c\,d\log\det_E(1+B)).
\]
Here \(B(1+B)^{-1}=1+(1+B)^{-1}\) and the matrix logarithmic determinant identity applies. The approximant trace parts in the two recursive characters contribute \(\Res_E\tr_E B(c\,d\log b+dc)\) by \(C' d\log T'_0-C d\log T_0=c\,d\log b+dc\). The determinant character ratio is \(\AS_E(c)(\det_E(1+B))\), contributing \(\Res_E c\,d\log\det_E(1+B)\). All four terms together reduce to the residue of \(d(c\tr_E B)\), which vanishes. This proves equality of the transported simple characters for every pair of ordinary representatives in the fixed lower field. In particular no invalid upper-half linearization of \(\AS_E(c)\) on the entire determinant subgroup is needed.

Finally \(\bar\beta'-\beta\in P^{1-m}\) identifies the two
weight lines by step~2. For each \(z\in L^\times\) the relative
operator lies in \(1+P^w\subset H^1\) with value \(\AS_L(c)(z)\),
exactly the ratio of the two prescribed labels. Thus
\eqref{eq:even-oriented-ratio} identifies the extensions on every
field element, including the odd class. The two maximizing
residuals need not be used as the same lift. Their leading digits
agree by the formula in step~2, since the relative changes of
\(\gamma\) and \(C\) have positive depth. Compact induction gives
the asserted isomorphism.
\end{proof}

\begin{lemma}[Tame changes of the complete field label]
\label{rev-even-tame-covariance}
The constructed even-Swan pair is equivariant for tame quasi-characters, including their unramified values.
\end{lemma}
\begin{proof}
Let
\(\mu\) be any tame quasi-character of \(F^\times\).
Choose the tame \(\phi\) of \(E^\times\) with
\(\phi\circ N_{L/E}=\mu\circ N_{L/F}\).
On residue units \(\phi=\mu^2\), since the two ramification
degrees are two and four. The norms of a uniformizer both have
valuation one, so its value determines the remaining unramified
factor uniquely; principal units contribute one. Replace the
lower rank-two input by its twist by \(\phi\). This leaves
\(\gamma,C,\beta,T\) fixed, and multiplies \(\xi\) by
\(\mu\circ N_{L/F}\). On the quartic type the twist by
\(\mu\circ\det_F\) is trivial on \(J^1\) and has exactly those
new field values. The normalized overlap on odd valuations is
multiplied by the same character. The physical output is therefore
\(\pi\mu\).

Write \(R_1,R_2\) for the two inverse blocks on the \(b\)-line,
and \(W_1,W_2\) for their raw quartic local Fourier transforms.
The two \(R_i\) have identical restrictions to wild inertia:
after tame induction each restriction is the direct sum of the
conjugate wild restrictions, and \(\phi\) is trivial on all of
them. Set \(s=2m\). For this conductor calculation we may
remove unramified twists and use the canonical extensions of
\cite[Theorem~2.2.2.2]{Laumon} for \(R_i\) and \(R_j^\vee\)
at infinity, tame at zero. The same argument as in
Lemma~\ref{rev-even-quadratic-fourier} gives
\[
 \Sw(W_i\otimes W_j^\vee)
    =s^2-2s(s-4)+\Sw(R_i\otimes R_j^\vee).
\]
Indeed the transforms of the zero extensions are lisse of
rank \(s\) on the entire affine line since the input break
at infinity exceeds one. Their wild germs are \(W_i,W_j^\vee\)
on inertia by Fourier duality in characteristic two. Each tame
complement has rank \(s-4\). Hence the product has compact Euler
characteristic
\[
 s^2-2s(s-4)-\Sw(W_i\otimes W_j^\vee).
\]
Integrating the kernels first restricts to the diagonal with
a Tate twist. On the input torus the Euler characteristic is
\(-\Sw(R_i\otimes R_j^\vee)\), even for \(i=j\), since this
uses the full compact complex. In particular the three output Swans for \(i=j=1\),
\((i,j)=(1,2)\), and \(i=j=2\) are equal.

By the ramification-filtration definition of Swan, twice the
mixed Swan minus the two self Swans is
\[
 \int_{0}^{\infty}
   \bigl\|\operatorname{ch}(W_1|_{G^u})-
          \operatorname{ch}(W_2|_{G^u})\bigr\|^2_{G^u}\,du .
\]
Here \(\|\chi\|_H^2=\langle\chi,\chi\rangle_H\) is the finite-group character norm on each ramification image; the mixed invariant dimension is symmetric.
The integral vanishes, hence the two restrictions to wild inertia
are isomorphic, taking sufficiently small \(u>0\) in a common
finite inertia quotient. The restriction of \(W_1\) to wild
inertia is irreducible: the tame orbit length is odd and divides
four, and a cyclic tame stabilizer contributes multiplicity one
by Proposition~\ref{prop:tame-split}. Consequently the intertwining
line \(\Hom_{P_F}(W_1,W_2)\) yields \(W_2=W_1\nu\)
with \(\nu\) tame. The already proved determinant comparison
gives \((\nu/\mu)^4=1\). Since \(k^\times\) has odd order,
\(\nu/\mu\) is unramified. Its standard epsilon-factor exponent
at the logarithmic character is \(2m\equiv2\bmod4\); the scalar
comparisons for both data imply \((\nu/\mu)(T)^2=1\).

Take the aligned quadratic test for the new data. Moving \(\mu\)
to the old test only changes its field label by tame and
unramified characters. Both resulting periods compare by the
aligned-label calculation, and their common Swan is \(2m+r\),
which is odd. The unramified sign must therefore be \(+1\).
This proves \(W_2=W_1\mu\) for the arithmetic representations,
also for nonunitary unramified parts by transport.
\end{proof}

\subsubsection{Change of the type field and independence of the inverse}

\begin{lemma}[Changing the lower quadratic type field]
\label{rev-even-moving-field}
Isomorphic lower extended types realized in different embedded quadratic fields define the same quartic representation.
\end{lemma}
\begin{proof}
Let \(E=k((u))\), \(b=b_0u^{-d}\), and fix an abstract filtered two-dimensional \(E\)-space \(V\) with
period-two chain and the same scalar ordinary coefficient \(C\). After common-chain conjugation suppose
two realizations of the same minimal odd quadratic extended type have coefficients
\(\gamma,\gamma'\in\End_E V\) of degree \(-r\) and \(c=\gamma'-\gamma\in P_B^{1-j}\),
\(j=(r+1)/2\). They need not generate isomorphic fields. For \(z=a+d_1\gamma\in E[\gamma]^\times\) put
\(z'=a+d_1\gamma'\), so \(z'z^{-1}\in1+P_B^j\). Indeed the two monomials \(a,d_1\gamma\) have opposite
valuation parities; the change of the second has relative grade at least \(r+1-j=j\). Their grading
degrees and residue are unchanged. Consequently the two groups \(E[\gamma]^\times(1+P_B^j)\) and
\(E[\gamma']^\times(1+P_B^j)\) coincide, and equal extended characters give their field-character
ratio by the linear ordinary trace on this relative factor.

For two realizations in the same rank-two supercuspidal,
remove the common scalar twist and choose an intertwiner by
Mackey's formula. Write \(P_1,P_2\) for the two chain radicals
after this conjugation. The ordinary characters agree on
\(1+(P_1^j\cap P_2^j)\). Trace duality puts the coefficient
difference in \(P_1^{1-j}+P_2^{1-j}\). Hence one matrix
approximates each coefficient to grade \(1-j\) in its own
chain. It translates both chains by \(-r\), since the relative
precision is \(r+1-j=j>0\). Multiplying by \(u^j\) gives
a common translation by one. Its polynomial is Eisenstein
by topological nilpotence and determinant valuation one.
Both chains consist of fractional ideals of the resulting
quadratic valuation ring, so coincide up to shift. This gives
the asserted single annihilator bound. The two full groups
now coincide by the preceding calculation, and intertwining
on their intersection gives equality of the extended characters
even on elements of odd valuation.

We use \(F_0=k((T_0)), T_0=b/C\), throughout. Work in one common ordered basis \((v_0,v_1,uv_0,uv_1)\) of weights \(0,1,2,3\) over \(F_0\), where \((v_0,v_1)\) is a chain basis over \(E\). This basis need not consist of the same field elements in the two fields. Take a formal variable \(t\), fixed by all field derivations, and set
\[
 \gamma_t=\gamma+tc,\quad \beta_t=C+\gamma_t,
 \quad T_t=b\beta_t^{-1},\quad z_t=a+d_1\gamma_t,
 \quad \widehat z_t=\Phi_t^{-1}z_t\Phi_t,
 \quad \widehat\beta_t=\Phi_t^{-1}\beta_t\Phi_t .
\]
Here \(\Phi_t\) sends the coefficient powers of \(T_0\) to the operator powers of \(T_t\) on the indicated four basis vectors. The resulting hatted matrices are \(F_0\)-linear since their unhatted inputs commute with \(T_t\). Write \(\Phi,\widehat z,\widehat\beta\) for the value at \(t=0\). At \(t=1\), the maps \(\Phi_t,\widehat z_t,\widehat\beta_t\) identify the two physical fields through their trait variables.

Before differentiating, write \(\Delta=2m-r\) and \(w=2m+1-j=\Delta+j\). The operator \(h_t=T_t/T_0-1\) has constant degree at least \(\Delta\) and its coefficient of \(t^n\), \(n\ge1\), has degree at least \(nw\). This follows by the geometric inverse for \(\beta_t\), without commuting \(c\) with \(\gamma\). On a basis coefficient \(T_0^i\) the substitution is \(T_0^i(1+h_t)^i\), also for negative \(i\). It follows that \(\Phi-1\) raises valuation by \(\Delta\), and the degree-\(n\) coefficients in each of \(\Phi_t,\Phi_t^{-1}\) for \(n\ge1\) raise it by at least \(nw\). All series converge on putting \(t=1\). In particular \(\widehat\beta_1-\widehat\beta\in P^{1-j}\), and the common split group \(1+P_B^j\) and the deep ordinary group carry identical recursive character values.

Put \(G_t=z z_t^{-1}\) on the common \(E\)-space and \(G_t^{\rm phys}=\widehat z\widehat z_t^{-1}\) on the \(F_0\)-space. The \(t^n\) coefficient of \(G_t-1\) has degree at least \(nj\). For every \(n\ge1\) the coefficient of \(G_t^{\rm phys}-G_t\) has degree at least \(nj+\Delta\). For detail, first use \(\Phi^{-1}G_t\Phi\), whose corresponding coefficient differs by cost \(\Delta\). In the remaining comparison at least one positive-order coefficient of \(\Phi_t^{\pm1}-\Phi^{\pm1}\) occurs. Each such order costs \(w\) per degree, and an order from \(z_t^{\pm1}\), after dividing by its old valuation, costs at least \(j\); since \(w=j+\Delta\) this gives the bound. Thus the physical groups coincide, with the field comparison in \((1+P_B^j)(1+P^{m+1})\), as \(j+\Delta\ge m+1\). Their identical Heisenberg groups and upper recursive actions have already been noted.

It remains to compare the field action. The change \(G_t^{\rm phys}G_t^{-1}\) is ordinary; replacing its relative increment by \(G_t^{\rm phys}-G_t\) in the \(\widehat\beta_1\)-trace costs grade \(2j+\Delta-2m=1\). Replacing \(\widehat\beta_1\) by \(\widehat\beta\) there and in its separate recursive factor on \(G_t\) is also invisible. Consequently the quartic correction, after its determinant factor \((\chi\AS_E(C))(\det_E G_t)\), is the residue at \(d\log T_0\) of
\[
 \tr_{F_0}\big(\widehat\beta (G_t^{\rm phys}-G_t)
                                   +(\widehat\beta-C)(G_t-1)\big).
\]
All its terms of order \(\ge2\) in \(t\) vanish under the character even after putting \(t=1\): for the first use \(2j+\Delta>2m\), for the second use \(\widehat\beta-C\in P^{-r},\ 2j>r\). Thus this residue is exactly its first variation. In the labels, \(\chi(\det_E G_t)\) cancels by definition. The two \(C\)-parts of \(\AS_{L_t}(\beta_t)(z_t)\) cancel \(\AS_E(C)(\det_E G_t)\) by the trace-logarithmic determinant identity.

The lower ordinary trace and the remaining change of the \(\gamma_t\) Artin--Schreier terms are likewise exactly first-order. For the change of the \(\gamma_t\) Artin--Schreier terms, use \(\Res_E\tr_E(\gamma_t(dz_t)z_t^{-1})\) for each original field label, by the matrix residue identity \eqref{eq:matrix-residue-totally-ramified}, including the radicial case. The coefficient-derivative \(u\partial_u\) on the fixed \(E\)-basis preserves every chain grade; hence the \(t^n\) coefficient of \((u\partial_u z_t)z_t^{-1}\), for \(n\ge1\), has grade at least \(nj\). The products of order \(\ge2\) gain either \(2j-r\) or \(j+(1-j)\), both positive. The same bounds apply to replacing \(\gamma'\) by \(\gamma\) in the ordinary factor from the common rank-two type. Thus no differentiation of a multiplicative character, or limiting assertion about representations, is being used.

Assume first that the original scalar-extension tower \(L/E,\ L/F\) is separable, \(F=k((T)), T=b/\beta\). Over \(E\), write
\[
                       c=M_{c_0}+[S,\gamma],\qquad c_0\in L.
\]
This decomposition follows by diagonalizing the regular separable quadratic \(\gamma\); the multiplication algebra is exactly the diagonal part and the image of the commutator is its complementary off-diagonal part. Conjugating the whole family over the dual numbers by \(1+tS\) replaces \(c\) by \(c_0\). Such an infinitesimal basis change contributes only commutators in the traces above. For the physical matrix of \(z_t\) it conjugates its \(F_0[t]/t^2\) presentation by the change between the two transported bases; its infinitesimal trace contribution against the commuting \(\widehat\beta,\widehat z\) vanishes. On the \(E\)-side the extra basis derivative in \(\tr(\gamma_t(dz_t)z_t^{-1})\) likewise has zero trace because \(\gamma_t,z_t\) commute. No bound on the denominator of this auxiliary algebraic splitting is used.

We may therefore compute in the scalar field \(L\), with \(\dot z=d_1c_0\), \(\dot T/T=-c_0/\beta\). In fixed physical trait \(T\) the infinitesimal variation of \(z\) is \(\dot z-(dz/dT)\dot T\): explicitly the infinitesimal field substitution which sends \(T+t\dot T\) to \(T\) sends an element to itself minus \(t\dot T\, d/dT\) of that element. Comparing its basis with the transported \(\Phi_t\)-basis again only contributes a trace-zero commutator. By trace--residue compatibility the quartic expression above consequently has residue
\[
 \Res_L\left((\beta\,d\log T-C\,d\log T_0)
                       \frac{\dot z}{z}+c_0\,d\log z\right).
\]
Here the second approximant trace uses the two copies of \(E\) over \(F_0\); its identity \(\Res_{F_0}\tr_{F_0}(C G) d\log T_0=\Res_E\tr_E(C G)d\log T_0\) holds even if \(E/F_0\) is inseparable (in that case both sides vanish). By \(T=b/\beta,T_0=b/C\) the first differential is \(\gamma\,d\log b+d\gamma\) in characteristic two. The lower ordinary and Artin--Schreier expressions instead give
\[
 \Res_L\left(\gamma\,\frac{\dot z}{z}\,d\log b
                         +c_0\,d\log z+\gamma\,d(\dot z/z)\right).
\]
Their difference is \(\Res_L d(\gamma\dot z/z)=0\). This establishes the first-variation identity.

Finally the original first-variation identity, formulated before diagonalization solely in \(F_0\)-matrix and \(E\)-matrix coordinates, extends to all inseparability possibilities by continuity. Successively higher perturbations of \(\gamma\) preserve its odd, field-generating graded digit. The displayed convergent coefficient-substitution expansions, their inverses, multiplication and inversion of any fixed nonzero \(z=a+d_1\gamma\), and matrix traces are continuous in these entries. Logarithmic derivatives preserve the respective filtrations, and a residue sees finite precision. No discriminant occurs in these coordinate expressions. Separable quadratic \(L/E\) is dense by adding a sufficiently deep matrix diagonal entry if the quadratic trace is zero. Once this extension is separable, one may further add an arbitrarily deep scalar \(u^{2N}\) to \(\gamma\), keeping that field fixed. If \(dT=0\) then the numerator \(\beta\,db-b\,d\beta\) of \(dT\) changes by the nonzero \(u^{2N}db\), since \(d=m-2\) is odd and \(L/E\) is separable. Thus \(L/F\) is separable in a dense set as well. The finite coordinate identity just proved holds in the limit. This establishes the field/principal comparison including inseparable realizations.

We record the identity before imposing equality of either
pair of field characters. Denote the two realizations by
subscripts \(1,2\), put \(g=z_1z_2^{-1}\),
\(\widehat g=\widehat z_1\widehat z_2^{-1}\), and write
\(A_i=\AS_{L_i}(\beta_i)(z_i)\). The calculation gives
\begin{equation}\label{eq:even-moving-field-ratio}
 \theta(\widehat g)=
   \frac{A_1}{A_2}\,\chi(\det_E g)\,
           \psi_E\big(\tr_E(\gamma_1(g-1))\big).
\end{equation}
Indeed the \(C\)-part of \(A_1/A_2\) is
\(\AS_E(C)(\det_E g)\), and the residual difference is the
exact differential just computed. Only the restriction of
\(\chi\) to \(\det_E(1+P_B^j)\) occurs here. The same identity
therefore holds for two scalar characters agreeing just there,
provided the recursive character is common on the indicated
split and deep subgroups. No field value of the second extended
type was used to evaluate \(\theta(\widehat g)\).

Now \(\widehat\beta_2-\widehat\beta_1\in P^{1-j}\subset P^{1-m}\).
For the given isomorphic lower types, \eqref{eq:even-moving-field-ratio}
gives agreement of the upper principal characters by testing
principal \(z_1\), and hence identifies the \(J^1\)-actions.
For all \(z_1\) it gives \eqref{eq:even-oriented-ratio} by
\eqref{eq:even-lower-full-label}, since the two valuations
are equal. The common upper line of
Lemma~\ref{rev-even-representative}, step~2, now identifies the
full extended actions, whence the compact inductions agree.
\end{proof}

\begin{lemma}[Comparison for a fixed higher even presentation]
\label{rev-even-all-tests}
At the scalar minimum \(2m\), with \(m>1\) odd, each pair \((W,\pi)\) constructed with the prescribed sign
satisfies \eqref{eq:matching-relation} for every character and generic
quadratic test, including dual identities. So does each simultaneous
scalar twist \((W\mu,\pi\mu)\), for any quasi-character \(\mu\) of \(F^\times\).
\end{lemma}
\begin{proof}
Lemma~\ref{rev-even-determinant-gj} identifies the determinant and
standard factor. For a scalar test of Swan $h$, use
Lemma~\ref{rev-even-tame-and-first} at $h\le1$,
Proposition~\ref{rev-even-even-scalar} at positive even $h$, and
Proposition~\ref{rev-even-odd-scalar} at odd $1<h<m$. The proof
of Lemma~\ref{rev-even-boundary-stability} gives strict determinant
stability at $h>m$ and the boundary value at $h=m$.

By the quadratic type classification used in
Theorem~\ref{thm:local-ramified-quadratic-pairs} the two
possibilities are a regular unramified induction and a twist
of a ramified minimum. In the former case the test break is
integral and differs from \(m/2\), since \(m\) is odd.
Proposition~\ref{rev-even-unram-tests} gives its comparison.
Write a ramified test as \(\tau_0\chi\), where \(\tau_0\) is
minimal of odd Swan \(n\). A scalar of break less than \(n/2\)
leaves the test minimal. Write \(r\) for the lower minimum of
the source and \(t=2m-r\). For a minimal ramified test, the cases
\(n\ne m\), or \(n=m\) with distinct leading residues or \(t=1\),
follow from the arithmetic and integral resultants in
Lemmas~\ref{rev-even-distinct-arithmetic}
and~\ref{rev-even-distinct-native}.

It remains to consider \(n=m\), matching leading residue and
\(t>1\). Put \(a=(m+1)/2\) and \(j=(t+1)/2\), and let \(v\)
be the valuation of the polynomial difference \(Q\) in
Lemma~\ref{rev-even-collision-ordinary}, with \(v=\infty\) for
exact agreement. Here \(j\) measures the polynomial defect;
the group depth \((r+1)/2\) of Lemma~\ref{rev-even-representative}
is \(m+1-j\). Matching leading residues gives \(v\ge1\).
If \(1\le v<\min(a,j)\), then \(v<t/2\) because
\(v\) is integral and \(t=2j-1\). Lemma~\ref{rev-even-collision-ordinary}
gives the comparison when \(2v\le j\), and
Proposition~\ref{rev-even-angular-identity} gives it when \(2v>j\).
Indeed \(a-v<\lceil(r+1)/4\rceil=a-\lfloor j/2\rfloor\)
is precisely the latter inequality.

For \(v\ge j\) the change in the divided residual has degree
at least \(2j=t+1\). Use the test polynomial as a maximizing
polynomial of the source. Lemma~\ref{rev-even-collision-saturated}
keeps the lower product and simple character fixed, and
Lemma~\ref{rev-even-representative}, step~2, keeps the oriented
extension fixed. For \(a\le v<j\) instead keep the source
polynomial and restrict the \emph{given} inducing character of
the test to the new quadratic field group by
Lemma~\ref{lem:period-common-ordinary-presentation}. The restriction
includes the ordinary correction at a uniformizer.
Both procedures give a common polynomial. On its field the
aligned formula of Lemma~\ref{rev-even-aligned-units} applies if
the residual character is trivial on \(U^{\lceil(r+1)/4\rceil}\).
Otherwise Proposition~\ref{rev-even-ordinary-perturbation}
compares the full character. In particular the sign in an odd
valuation class has already been fixed before applying any
converse theorem.

Finally, if \(\Sw\chi>n/2\), apply
Proposition~\ref{rev-even-balanced-scalar} for even scalar Swan
and Proposition~\ref{rev-even-scalar-descent} for odd scalar Swan.
There is no equality \(\Sw\chi=n/2\), since scalar breaks are
integral and \(n\) is odd. The shorter argument of
Lemma~\ref{rev-even-below-source} requires both
\(2\Sw\chi<m\) and \(2n<m\).
Lemma~\ref{rev-unequal-ranks} gives Euler factors one in both dualities.
Transfer the source twists to the tests and apply
Lemma~\ref{rev-all-normalizations} for duals and non-supercuspidal
generic tests.
\end{proof}

\begin{proposition}[Choice independence and recovery of the lower input]
\label{rev-even-choice-independence}
The quartic representation is independent of the auxiliary type choices. Conversely, the quartic extended type determines the lower input up to conjugacy, including its uniformizer value, even when its defining quartic coefficient field changes.
\end{proposition}
\begin{proof}
\proofstep{1}{Forward independence}
Write \(\pi(W)\) for any attached output at a minimum.
Lemma~\ref{rev-even-all-tests} and Lemma~\ref{lem:loc-converse}
make its isomorphism class independent of its forward presentation. If \(W'\simeq W\mu\) is another minimum in the same
scalar orbit, each rank-one or rank-two test \(\tau\) gives
\[
 \gamma(z,\pi(W')\times\tau)=
 \gamma(z,W\otimes\rho_{\tau\mu})=
 \gamma(z,\pi(W)\times(\tau\mu))=
 \gamma(z,(\pi(W)\mu)\times\tau).
\]
The additive character is fixed throughout, and equality of central
characters follows from the determinant comparison. The middle test is
legitimate by scalar twisting in ranks one and two; all its
conductors have just been treated. Local converse on the two representations gives \(\pi(W')\simeq\pi(W)\mu\), including any
self-twist of \(W\). Defining the output on a higher member of the
orbit by scalar twist of a minimum is therefore independent of the
choice of minimum or twisting character. For a tame character the
field-label comparison is also given directly by Lemma~\ref{rev-even-tame-covariance}.
The same displayed identity
transfers all rank-one and rank-two comparisons to it. The reverse
isomorphism-class assertion requires the separate recovery of the
lower inverse datum from the quartic type.

\proofstep{2}{The common chain and the middle grade}
Work first at a fixed choice of the tame trait and its normalized leading root; the conjugate choices
give the prescribed tame orbit. One can fix the same tame trait by starting with a common degree-two
monomial \(T^i b^{j}\), where \(4i-2(m-2){j}=2\). The residue of \(b(T^ib^{j})^{m-2}\) fixes \(\ell\), and its
principal part has a unique \((m-2)\)-th root. The other identifications of this tame cover and its
Frobenius components conjugate the inducing data and leave the induced representation isomorphic.

First identify the two full period-four orders by a choice of
chain bases. Both strata have level \(2m\) by the Swan formula.
The parameter fields are maximal and totally ramified, so the
inducing groups are \(D^\times J^1\) for the respective fields
\(D\), and the inducing representations extend the Heisenberg
representations. Thus they are central types in the sense of
\cite[\S3.1]{BHLiftII}. They intertwine by Mackey's formula,
so \cite[\S3.2, Corollary~1(ii)]{BHLiftII} conjugates them
by a unit of the common order. This identifies the groups and
their representations without identifying the two parameter
fields. Write \(J\) for the common inducing group. Here \(J^1\) is its maximal
normal pro-\(2\) subgroup by the residue and valuation quotients. The scalar subgroup of its
nondegenerate Heisenberg action is \(H^1\); thus the upper type identifies these groups and their
character. Its normalized period-four chain is unique: a quartic field uniformizer in \(J\)
translates a normalized chain by one, so its first lattice is a fractional ideal for
\(\OO_F[\varpi_L]=\OO_L\). This determines the full ideal chain up to shift.

On this common chain \(m\) is intrinsic by the Swan. Also \(j=(r+1)/2\) is intrinsic: for \(1\le l<j\)
the image of \(J\cap(1+P^l)\) on the degree-\(l\) grade has dimension one, from the totally ramified
field, and at \(l=j<m\) it contains the two-dimensional grade of the split centralizer. For \(j=m\)
its image there is the full four-dimensional grade. This uses exactly \(J=L^\times(1+P_B^j)(1+P^m)\). In
particular both choices have the same \(\Delta=2m-r\).

Denote the two given physical coefficients by \(\beta_1,\beta_2\) as \(F\)-matrices. Equality on \(1+P^{m+1}\) first gives \(\beta_2-\beta_1\in P^{-m}\). One further grade is indispensable here. Let \(Q=P^m/P^{m+1}\); the radical of the commutator form of the Heisenberg representation is the same in both realizations, and on every lift of that radical the middle-quotient calculation of Section~\ref{rev-section-A20} identifies its scalar with the ordinary trace against the relevant \(\beta_i\). Thus \(\beta_2-\beta_1\) annihilates this radical in the grade pairing. In the perfect trace dual \(P^{-m}/P^{1-m}\), the annihilator is precisely \(\operatorname{im}(\operatorname{ad}\beta_2:Q\to P^{-m}/P^{1-m})\): its transpose is the same commutator pairing. Conjugate \(\beta_2\) by \(1+Z\), \(Z\in P^m\), to remove this discrepancy. Higher commutators have positive grade relative to \(-m\). This is conjugation within \(J^1\), preserving the type up to its internal action. We henceforth have
\[
                        \beta_2-\beta_1\in P^{1-m}.
\]

\proofstep{3}{The common scalar coefficient}
Identify the two tame linear structures recovered from \(b_i=T\beta_i=\ell u_i^{-d}\) on the
common physical space. The ratios of the \(b_i\) have relative grade at least \(m+1\). A degree-two monomial in \(T,b_i\) has identical leading map for
\(i=1,2\), because \(b_2/b_1\equiv1\) through relative grade \(m\).
Choose this common leading scalar digit; Hensel lifting of the odd root
in each field then gives compatible normalized roots.
Then \(u_2-u_1\) has relative grade at least \(m+1\). Indeed at any first proposed discrepancy in a
smaller positive grade the derivative of the odd-power map, after removing the common powers of \(u\),
is \(1+\Ad u+\cdots+(\Ad u)^{d-1}\), or the corresponding inverse version. On
each grade \((\Ad u)^2=1\), so this derivative is invertible as in
Section~\ref{rev-section-A20}.

Identifying the abstract \(E=k((u))\)-spaces by coefficient substitution \(u_1\to u_2\) in any fixed
pair \(v_0,v_1\) of chain generators of degrees zero and one thus differs from the identity by
filtration \(m+1\). This follows termwise from the power-difference formula even though the two
operators need not commute. The resulting two \(E\)-linear matrices \(\beta_i\) in that common
abstract space differ by degree at least \(1-m\).

On the physical side, the \(F\)-linear map between the two four-vector bases \((v_0,v_1,u_iv_0,u_iv_1)\)
is itself in \(1+P^{m+1}\). Consequently the simple characters and extended types agree in the
corresponding shared numerical physical trait coordinates.

For precision about this choice of pair basis, all backward and forward charts here may use the indicated pair. For any two split identifications of the same fixed embedded datum, including the backward chart of Section~\ref{rev-section-A20} in its maximizing basis, each identification and its inverse differs from the identity by filtration \(\Delta\). On the common abstract \(B\in P_B^j\) the physical images differ by \(P^{j+\Delta}\subset P^{m+1}\), and the discarded product in their ordinary correction has grade \(2j+\Delta-2m=1\). Therefore their ordinary characters agree on the physical group: the two remaining approximant traces are both \(\Res_{F_0}\tr(CB)d\log T_0\), and their determinant character uses the identical abstract determinant. Their field and deep ordinary restrictions already agree. The prescribed overlap orientation is determined by the maximizing polynomial in the same physical field, so the extended action agrees as well. This justifies using a common abstract pair even if the original backward computations chose different maximizing bases.

We may take the same scalar \(C\) in the two resulting lower presentations. If \(r\ge m\), then
\(\Delta\le m\) and the same maximizing polynomial \(p,n\) works for both physical
\(X_i=T^{(m+1)/2}\beta_i\). Indeed these matrices have relative difference of degree \(m+1\); the
divided residual \((X^2+pX+n)/T\) therefore changes by degree at least \(m+1>\Delta\). Its odd leading
obstruction remains maximal for both. The Hensel lift of \(T_0(u)\) now uses the same
\(p,n,\ell\) and leading root, giving identical \(C=b/T_0\) on the abstract \(E\). If \(r<m\), both
lower \(\gamma_i\) on the common \(E\)-space already have grade at least \(1-m\). Hence \(C_2-C_1\in
P^{1-m}\) as well, since the corresponding \(\beta_i\)'s have just been compared in that grade.
This scalar difference is in the ordinary coefficient ambiguity \(\pp_E^{(1-m)/2}\). By the representative-change identity, take \(C_2=C_1\) in the second lower presentation without changing
either its lower input or the quartic type in the identified numerical physical coordinates.
In both cases fix this common \(C\), \(T_0=b/C\), and the common abstract split basis from now on. We
have two recovered minimal matrices \(\gamma_i\), both of level \(r\), with
\(\gamma_2-\gamma_1\in P_B^{1-m}\). All subsequent comparisons of the source simple characters are in
the shared numerical \(F_0\) presentation, identifying the physical trait variables in precisely that
common basis.

\proofstep{4}{Removal of the scalar digits}
Write \(\widehat\beta_i=\Phi_i^{-1}\beta_i\Phi_i\) and let \(s_E\) be the normalized residue corestriction of Section~\ref{rev-section-A20} to \(B=\End_E V\). Equality of the two simple characters gives for all \(D\in P_B^j\)
\[
   (\chi_2/\chi_1)(\det_E(1+D))
       =\psi_E\tr_E\big(s_E(\widehat\beta_2-\widehat\beta_1)D\big).
\]
The \(\AS_E(C)\) and the ordinary approximant traces are now identical. If \(c=\gamma_2-\gamma_1\) has first degree \(-h\), then \(h\le\min(r,m-1)\); the difference form of the leading-derivative formula of Section~\ref{rev-section-A20} is
\[
       s_E(\widehat\beta_2-\widehat\beta_1)=c\pmod{P_B^{-h+\Delta}}.
\]
Indeed write \(h_i=T_i/T_0-1\). Each has degree \(\Delta\), and \(h_2-h_1=c/C\) modulo degree \(2m-h+\Delta\). In the expansions \(\Phi_i=1+h_i D_0+\sum_{n\ge2}h_i^n D_0^{[n]}\), with coefficientwise logarithmic divided differences, each higher difference has at least one changing factor (degree \(2m-h\)) and a further unchanged factor (degree \(\Delta\)). These estimates also hold for the inverses. Thus the difference in \(T_0^{-1}\Phi_i^{-1}M_b\Phi_i\) is \(T_0^{-1}M_{c/C}D_0(M_b)\) modulo grade \(-h+\Delta\); all \(E\)-linear \(h_i\) commute with \(b\). Corestriction preserves degrees, is bimodular, and sends \(D_0(M_b)\) to \(b\), which proves the assertion. No assumption that the two lower matrices commute is made.

If \(h\ge j\), test this leading digit on determinant-one elements of \(1+P_B^h\). In odd degree the two
independent off-diagonal root matrices of the split period-two chain force each of its off-diagonal
leading residues to vanish. In even degree use \(\diag(1+t,(1+t)^{-1})\) for
\(v_E(t)=h/2\): the two diagonal leading residues must coincide, since the quadratic remainder has
strictly positive trace degree. Thus a nonzero leading digit can only be \(E\)-scalar and of even grade,
hence \(h<r\).

Choose an \(E\)-scalar \(c_0\) with that digit, and a character \(\alpha\) of Swan \(h/2\) with ordinary
coefficient \(c_0\) (the strict upper-half additive character extends from its unit subgroup). Refactor
the second lower input by \(\tau_{0,2}\mapsto\tau_{0,2}\alpha\), \(\chi_2\mapsto\chi_2\alpha^{-1}\);
take \(\gamma_2+c_0\) and \(C-c_0\). This preserves the embedded coefficient and the quartic
type by fixed-coefficient refactorization. As \(h\le m-1\), we may then take the scalar representative
of the new \(\chi_2\) back to the common \(C\), by the ordinary-representative perturbation. The
lower representation \(\chi_2\tau_{0,2}\) has not changed. Nor has its quartic type as an extended type
in the common coordinates: the representative-change lemma uses coefficient substitution in the
identical four-vector basis and identifies both physical variables, precisely the comparison used here.
With \(C\) again identical the new \(\gamma_2-\gamma_1\) gains at least one grade. Induction therefore
terminates with
\[
                         \gamma_2-\gamma_1\in P_B^{1-j}.
\]

\proofstep{5}{The full twisted lower character}
At this stage the two lower groups \(L_i^\times(1+P_B^j)\) are identical, by the coefficient lift
\(a+d\gamma_1\mapsto a+d\gamma_2\). The last determinant identity now makes \(\chi_2/\chi_1\) trivial on
\(\det_E(1+P_B^j)\) (the preceding difference estimate is also valid if \(h<j\)). In particular the
two \emph{twisted} lower ordinary characters agree on this entire subgroup.

Denote the lower characters, including their scalar twists,
by \(\rho_i\), and write \(z_i=a+d_1\gamma_i\ne0\).
Then \(g=z_1z_2^{-1}\in1+P_B^j\). The corresponding physical
ratio \(\widehat g=\widehat z_1\widehat z_2^{-1}\) belongs
to \(H^1\) by Lemma~\ref{rev-even-moving-field}. We shall use
\eqref{eq:even-moving-field-ratio} with \(\chi=\chi_1\).
Its only determinant argument is \(\det_E g\), where the
last calculation gives \(\chi_1=\chi_2\). In particular it
does not require equality on either \(N_{L_i/E}z_i\).

In comparing orientations we may use the same degree-zero
cyclic vector in the two field realizations on the common chain.
Indeed, in either realization changing this vector by multiplication
by \(a\in L^\times\) conjugates the graded polarization by \(M_a\),
transporting its trace weight since \(M_a\) commutes with \(\beta\).
It carries the weight vector \(v\) to \(\Lambda(a)v\) up to
normalization. The operator \(\Lambda(a)\) is a scalar multiple of a
unitary operator by irreducibility on \(J^1\), and commutes with
the field operator in the overlap. Thus the normalized coefficient
is unchanged, even for a shift of the chain origin.

With this origin the lines coincide by
Lemma~\ref{rev-even-representative}, step~2, since the
coefficients still agree modulo \(P^{1-m}\). The common upper
representation gives \eqref{eq:even-oriented-ratio}, including
when \(v_{L_i}(z_i)\) is odd. Put \(A_i=\AS_{L_i}(\beta_i)(z_i)\).
Using \eqref{eq:even-lower-full-label} and then
\eqref{eq:even-moving-field-ratio} gives
\[
 \frac{\rho_1(z_1)}{\rho_2(z_2)}
 =\frac{\lambda_1(z_1)}{\lambda_2(z_2)}\frac{A_2}{A_1}
 =\chi_1(\det_E g)\,\psi_E\big(\tr_E(\gamma_1(g-1))\big)
 =\rho_1(g).
\]
The unramified factors cancel because the valuations are equal.
Thus \(\rho_1(z_2)=\rho_2(z_2)\) on the entire second field.
Together with the common restriction to \(1+P_B^j\) this proves
equality of the twisted lower inducing characters. Compact
induction recovers the same lower input, including its
unramified value, without a converse theorem in this direction.

\end{proof}

\begin{theorem}[The correspondence on higher even scalar orbits]
\label{rev-even-higher-comparison}
At the scalar minimum $2m$ with $m>1$ odd, the forward map of Section~\ref{rev-section-A20} and the recovery map of Proposition~\ref{rev-even-recover-input} give a bijection on the quartic scalar-twist orbits with irreducible
inertia. It commutes with scalar twist, and each pair satisfies
\eqref{eq:matching-relation} for every character and every generic
quadratic test, including the dual identities.
\end{theorem}
\begin{proof}
Proposition~\ref{prop:even-fourier-inverse} and Propositions~\ref{rev-even-quartic-field} and~\ref{rev-even-simple-character} construct the output; Proposition~\ref{rev-even-aligned-sign} fixes its sign. Proposition~\ref{rev-even-recover-input} constructs the lower inverse.
For the recovered rank-two parameter \(V=\chi V_0\),
\(\Sw\chi=m>\Sw(V_0)/2\) and \(V_0\) has irreducible wild restriction.
Nontrivial tame rotations change the highest scalar digit by \(\zeta^{-m}\ne1\), since \(\gcd(m,m-2)=1\).
Thus tame induction has irreducible inertia, rank \(2(m-2)\), Swan \(2m\), and break \(m/(m-2)>1\).
The local Fourier equivalence of Definition~\ref{def:local-fourier-functors}
gives irreducible inertia and rank \(2m-2(m-2)=4\).
Proposition~\ref{prop:even-fourier-inverse} shows that the normalized
transform is involutive with its arithmetic Frobenius action.
For a given extended type use \eqref{eq:even-lower-full-label}.
On returning forward, \eqref{rev-even-eq-7-star} and the
transport in Proposition~\ref{rev-even-recover-input} restore
the simple character. The recovered label restores \(\lambda\)
on all field elements, so \eqref{eq:even-oriented-ratio} restores
the extended action. Conversely on a forward presentation
the same maximizing polynomial recovers \(C,\gamma\) by
Hensel uniqueness, and \eqref{eq:even-lower-full-label}
recovers \(\xi_0\). Proposition~\ref{rev-even-choice-independence}
makes these inverse identifications independent of choices.

The two minima correspond by Proposition~\ref{rev-twist-minimal}
and Lemma~\ref{rev-even-automorphic-minimum}. More precisely,
Lemma~\ref{rev-even-all-tests} with the trivial rank-one test on
each simultaneous twist gives
\(\Sw(\pi\mu)=\Sw(W\mu)\) by comparison of the exponents.
Thus a twist taking either minimum to a minimum does so on
both sides. The forward equivariance of
Proposition~\ref{rev-even-choice-independence} and injectivity
at the minimum now give the inverse equivariance as well,
including stabilizers. This proves the assertion on whole
orbits, with the factors supplied by Lemma~\ref{rev-even-all-tests}.

\end{proof}

\part{The mixed-characteristic case}\label{part:mixed}

\chapter{Tame restriction and unramified induction}\label{ch:tame}

We begin the mixed-characteristic construction with the two
unramified inducing degrees. The orbit map of
Proposition~\ref{prop:unramified-candidate-bijection} is already
available. It remains to compare the local factors, including the
signs introduced by restriction of a quadratic type. We treat
integral minima here and complete the proof of
Theorem~\ref{thm:mixunr} in Chapter~\ref{ch:half}.

\section{Quadratic types under tame restriction}\label{sec:munr}\runningguide{Part \thepart\quad\S\thesection\qquad Quadratic types under tame restriction}

Throughout Part~\ref{part:mixed}, $F/\mathbf Q_2$ is finite. Write $e_F=v_F(2)$,
$K=F_2$, $L=F_4$, and $\sigma$ for the nontrivial automorphism of
$K/F$. Normalize $\psi_F$ to have conductor ideal $\pp_F$.
If $\Pi$ is supercuspidal of rank $n$, its depth is
$(a(\Pi)-n)/n$. Write $w$ for the central epsilon factor for the
indicated additive character. For a supercuspidal pair we frequently
compute the factor of $\Pi\times\tau^\vee$. This amounts to taking
the contragredient test in \eqref{eq:matching-relation}.

\subsection{The quadratic character under tame extension}\label{loc:cubic-restriction}
We apply Proposition~\ref{prop:tamelabel} with the trace lift of
\(\psi_F\). In particular for an unramified extension of degree four
the sign on a field uniformizer is \(-1\); the factor at a field
argument \(x\) is \((-1)^{v(x)}\). We record the separate cubic
calculation in the coordinates used below.

\begin{lemma}[Cubic transport of rank-two field characters]\label{calcs:A1.2}
Let \(J/F\) be totally tamely ramified of degree three, with the trace additive character. Let \(T\) have odd Swan conductor, and let \((\gamma,E,\xi)\) be a compact presentation of its rank-two correspondent. Then \(T_J\) has a compact presentation satisfying
\begin{equation}\label{calc:287a}
\fitmath{.86\linewidth}{{\gamma_J=\gamma,\quad E_J=EJ,\qquad
  \xi_J|_{U_{EJ}^1}=(\xi\circ N_{EJ/E})|_{U_{EJ}^1}.
       }}
\end{equation}
Quotients of field characters are transported by the same norm on principal units; this assertion does not prescribe their uniformizer values.
\end{lemma}
\begin{proof}
Write \(m=\Sw_F(T)\).

Apply Proposition~\ref{prop:tamelabel} to the individual
presentations before taking a quotient. Its valuation factor is
one on principal units. In the nonnormal case this uses the
general tame step there, descending the cyclic comparison over
the unramified quadratic extension by surjectivity of the norm
on principal units.

For the cyclic cubic specialization put \(M=3m,\ a'=(M+1)/2,\ q'=\lfloor M/4\rfloor\). By the preceding calculation one may take the transported coefficient itself.
Let \(p',n'\) be the trace and norm of an
actual compact coefficient over \(J\), and \(p,n\) those
of \(\gamma\). We have
\begin{equation}\label{calc:287b}
\fitmath{.86\linewidth}{v_J(n'/n-1)\ge q'+1,\qquad v_J(p'-p)\ge-q'.}
\end{equation}
For the embedded coefficient both differences vanish.
We verify below that the indicated precision holds for every
ordinary presentation of the same representation.

At a fixed coefficient the standard lower variations
and central character determine the field label on all
principal units. In fact with \(N=N_{EJ/J}\) one has
for any scalar \(\alpha\) of positive height \(<M/2\)
and any ordinary centre \(C\)
\begin{equation}\label{calc:287c}
\fitmath{.86\linewidth}{\frac{w_J(T_J\alpha)}{w_J(T_J)}
       =\psi_J(2C)\,\xi_J(1+C/\gamma)^{-1}
                                    \alpha(N(\gamma+C))^{-1}.}
\end{equation}
Here is a direct proof, also valid for a tame twist with \(C=0\).
In the period-two order with radical \(\mathfrak P\), the twist
adds \(C\) to the matrix coefficient on \(1+\mathfrak P^{a'}\).
Indeed for \(X\in\mathfrak P^{a'}\) the trace has order at least
\(\lceil a'/2\rceil>\Sw(\alpha)/2\) and the determinant has
order at least \(a'>\Sw(\alpha)\). The trace-dual translate
in the standard integral is
\[
 \gamma+C+\mathfrak P^{1-a'}
       =(\gamma+C)(1+\mathfrak P^{a'}),
\]
since \(M=2a'-1\). The ordinary character cancels the variable
additive phase on this coset. Division by the untwisted integral
cancels the identical volumes and absolute determinant powers.
The two constant phases give \(\psi_J(2C)\), and the label
evaluations give the two inverse characters in \eqref{calc:287c}.

For \(h=\Sw(\alpha)\le q'\), the increment \(C/\gamma\)
has order at least \(M-2q'\ge a'\), so the first two
factors cancel. The norm of \(1+C/\gamma\) is in
\(U_J^{q'+1}\), by the trace bound
\(\lceil(M-2q')/2\rceil\ge q'+1\). Thus the response is
\(\alpha(n)^{-1}\). Varying all these characters, including
the tame ones, gives the norm assertion of \eqref{calc:287b}.
On \(U_J^{q'+1}\) the centre has coefficient \(p\), since
\(2(q'+1)\ge a'\). Trace duality gives the other assertion.
Neither calculation requires a choice of isomorphism between
the coefficient fields.

All \(C\)
of orders \(-(M-1)/2,\ldots,-1\) occur, by extending
the ordinary character from its defining subgroup.
For integral \(C\) the value of the label is already
given by the ordinary law. Every principal unit is a
scalar principal unit times \(1+C/\gamma\) with
\(v_J C\ge-(M-1)/2\), by expansion in the basis
\(1,(\varpi_J^{a'}\gamma)^{-1}\) and scaling the
second basis vector by \(\varpi_J\). This proves determination on all principal units.
\end{proof}

\section{The unramified constructions and their local factors}\runningguide{Part \thepart\quad\S\thesection\qquad The unramified constructions and their local factors}

\begin{theorem}[Unramified induction in mixed characteristic]\label{thm:mixunr}
The orbit constructions with four and two unramified self-twists
give bijections with matching central characters and individual
standard and quadratic factors.
\end{theorem}

The inducing orbit is determined by Proposition~\ref{prop:unramified-candidate-bijection}.
We compare the local factors first for a regular leading residue of
degree four and then for a quadratic residue. Chapter~\ref{ch:half}
treats the half-integral minima. We return to the proof in
\S\ref{finish:thm:mixunr}.

\subsection{A regular quartic leading residue}\label{app:C1}

We take the leading element in the unramified quartic field. Its orbit has length four. The finite torus operator at an even level is normalized by its determinant. A proper subfield value is evaluated as an operator before taking the trace.

\begin{proposition}[Scalar factors of a regular quartic leading residue]
Let \(L/F\) be unramified quartic, let \(m=2j+1\ge1\),
and let \(\beta=\varpi^{-m}u\) have leading residue
of degree four. Suppose \(\Xi\) is ordinary at
\(\beta\) on \(U_L^{j+1}\). The regular compact
induction associated to \((\beta,\Xi)\) and the
parameter
\(\Ind_{W_L}^{W_F}
  (\unr_L(-1)\Xi)\)
have the same central character and determinant, and
the same complete gamma factor after every scalar
twist. A scalar of Swan conductor \(h\) gives
common Swan conductor \(4\max(m,h)\); both Euler
factors are one. The comparison holds for every
nontrivial additive character and retains the full
middle sum at even scalar height.
\end{proposition}

\begin{proof}
Write \(K_i^{(n)}=1+\pp_F^iM_n(\OO_F)\).
For odd depth put \(m=2j+1\ge1\), choose
\(\beta=\varpi^{-m}u\in L\) with \(\bar u\) of degree four over \(k\),
and let \(\Xi\) be a character of \(L^\times\) satisfying
\(\Xi(1+x)=\psi_F(\Tr_{L/F}(\beta x))\) on
\(U_L^{j+1}\). In an integral multiplication basis put
\[
\begin{gathered}
 J=L^\times K_{j+1}^{(4)},\qquad
 \Lambda(xk)=\Xi(x)\psi_F(\tr(\beta(k-I))),\\
 \Pi=\mathrm{c}\text{-}\Ind_J^{\GL_4(F)}\Lambda,
 \qquad \xi=\unr_L(-1)\Xi,\qquad
 V=\Ind_{W_L}^{W_F}\xi .
\end{gathered}
\]
The two character prescriptions agree on the intersection, and products
of two errors have valuation at least \(2(j+1)-m=1\).
Thus \(\Lambda\) is the one-dimensional regular simple type. Its central
character is \(\Xi|_{F^\times}\), equal to \(\det V\): the determinant
of unramified quartic induction and the restriction of the displayed
rectifier both have uniformizer value \(-1\).

The standard Godement--Jacquet test on \(K_{j+1}^{(4)}\), with the inverse
ordinary trace character, has Fourier support
\(\beta K_{j+1}^{(4)}\). Its volume and determinant weight cancel, giving
\[
 w(\Pi)=\Xi(\beta)^{-1}
                \psi_F(\Tr_{L/F}\beta).
\]
The rank-one Tate integral over \(L\) gives the same expression for
\(w(V)\): the unramified induction sign is \(-1\), and the rectifier at
\(v_L(\beta)=-m\) gives the other minus sign.
For a scalar character of height at most \(m\), use its ordinary
coefficient \(c\) on \(U_F^{j+1}\). Replacing \(\beta\) by \(\beta+c\)
and \(\Xi\) by \(\Xi(\chi\circ N_{L/F})\) gives the twisted type and
parameter. The leading residue still has degree four, so this proves
the scalar comparison in that range.

For scalar height \(h>m\), put \(k=\lceil h/2\rceil\) and
\(b=\lfloor h/2\rfloor+1\), and take an ordinary coefficient \(c\)
of \(\chi\). Use as reference the normalized induction
\(1\boxplus1\boxplus1\boxplus1\) with a spherical matrix
coefficient of value one at the identity. Twist both sources
by \(\chi\). For \(A=\beta,0\), respectively, take on
\(K_b^{(4)}\) the inverse trace character of \(cI+A\), extended
by zero. These are the required ordinary restrictions since
\(2b>h\). Both original integrals are the volume of this group.
The Fourier supports are
\[
 cI+A+\pp^{1-b}M_4(\OO_F),
\]
and hence the two multiplicative cosets
\((cI+A)K_k^{(4)}\), since \(h+1-b=k\) and
\(\varpi^h(cI+A)\) is integral invertible.
Write a point of either coset as \((cI+A)(1+Y)\).
Here \(k\ge j+1\), so the inverse source coefficient cancels
\(\psi_F(\tr(AY))\). After removing the endpoint the full
variable factor in both integrals is
\[
       \psi_F(c\tr Y)\,\chi(\det(1+Y))^{-1}.
\]
The determinant weights agree. This common integral is nonzero
by the reference functional equation, whose factor is the
fourth power of the Tate factor by multiplicativity.
Thus even when \(2k=h\) we need no linearization of the last
determinant digit. At the centre we obtain
\[
 \frac{w(\Pi\chi)}{w(\chi)^4}
 =\Xi(c+\beta)^{-1}
   \chi\!\left(\frac{N_{L/F}(c+\beta)}{c^4}\right)^{-1}
   \psi_F(\Tr_{L/F}\beta).
\]
Over \(L\) use the two Tate integrals with and without
\(\xi\), twisting both by \(\chi\circ N_{L/F}\).
On \(U_L^k\) the ordinary law of \(\xi\) cancels the phase
difference since \(2k>m\). Inducing the reference character
gives the four unramified twists of \(\chi\), with product
of factors \((-1)^h w(\chi)^4\) at conductor ideal \(\pp_F\).
The induction constant is common to the two Tate integrals.
The sign cancels the rectifier at \(c+\beta\), so the displayed
formula holds for \(V\chi\) with its full
middle factor. With \(h=\Sw(\chi)\), the same shells
give Swan conductor \(4\max(m,h)\) and both Euler factors are one,
so the complete
gamma factors agree for every scalar character. These calculations
use the raw conductor ideal \(\pp_F\); determinant covariance
restores every additive character. The first calculation below
specializes to \(m=1\).
\end{proof}

\subsection{Quadratic tests at odd depth}

\begin{lemma}[Rank-two tests at conductor sixteen]\label{calcs:C1.1}
For the regular unramified quartic compact and Weil candidates at conductor sixteen, the local factors agree for every supercuspidal rank-two test of Swan conductor at most two, including scalar-leading tests. The equality includes the signed local constant.
\end{lemma}
\begin{proof}
Let \(f(Z)=\det(Z-\beta)\), and put \(g(Z)=Z^2+pZ+n\), \(G=\left(\begin{smallmatrix}0&-n\\1&-p\end{smallmatrix}\right)\). For the normalized Swan-one test take \(p=0,\ n=-[t]/\varpi\). The same calculation will cover a depth-zero test with \(g=Z^2\), and a twist-minimal Swan-two test with \(g\) the minimal polynomial of \(B=-\beta_\tau\) in the unramified quadratic field \(K\). In the latter case \(G=M_B\) in the basis \(1,B\) and the opposite Whittaker type has ordinary character \(\psi(-\tr(Gx))\). Write \(H=g(\beta)\). In all three cases \(v(p)\ge-1,\ v(n)\ge-2\). In the basis \(1,\beta,H,\beta H\), the integral basis obtained by multiplying successive vectors by \(1,\varpi,\varpi^2,\varpi^3\) has reductions of degrees \(0,1,2,3\) in \(\bar u\), each monic. Thus the new coordinates of \(K_1\) are \(1+x\) with \(v(x_{ij})\ge1+i-j\). The matrix of \(\beta\) is upper Hessenberg with subdiagonal one. On \(N_4J\) use \(W(mj)=\psi_N(m)\Lambda(j)\), extended by zero. For \(m\in N_4\cap J\) its fixed first vector forces the field multiplier into \(1+\pp_L\), which proves compatibility of these two characters.

Take the ordinary JPSS integral with one extra row, at \(\left(\begin{smallmatrix}g_0&0\\X&I\end{smallmatrix}\right)\) where \(X=\left(\begin{smallmatrix}x_1&x_2\\0&0\end{smallmatrix}\right)\). The fixed last row eliminates the field multiplier modulo \(1+\pp_L\). Indeed, after rescaling to a primitive covector, its norm in the dual \(\OO_L\)-lattice first forces valuation zero. Reduction then gives a nonzero linear functional on \(k_4\) fixed by the multiplier. Multiplication by any nonzero element of \(k_4\) is invertible, so its residue has to be one. It remains to test membership in \(N_4K_1\). Row three forces \(x_1\in\pp^3,\ x_2\in\pp^2\). In \(m^{-1}\left(\begin{smallmatrix}g_0&0\\X&I\end{smallmatrix}\right)\) the entry \(23\) forces \((m^{-1})_{23}\in\OO\), so the bottom row of \(g_0\) lies in \(\pp^2\times(1+\pp)\). Remove the top-right entry of \(g_0\) on the left. Entries \(13,12\) now force \((m^{-1})_{13}\in\pp^{-1},\ (m^{-1})_{12}\in\OO\). Hence the complete quotient support consists of \(k=\left(\begin{smallmatrix}a&0\\l&d\end{smallmatrix}\right)\) with \(a,d\in1+\pp,\ l\in\pp^2\). Conversely all these representatives lie in the indicated lattice subgroup. The \(X\) terms have zero trace against \(\beta\), and the two top-block trace characters cancel. For the finite cuspidal test use a \(K_1^{(2)}\)-fixed vector normalized at one. The ordinary integral is the positive quotient volume of this cell times \(q^{-4}\), the self-dual measure of the extra row.

Write \(H^2=(v_0+v_1\beta)H+u_0+u_1\beta\). With \(a_3=[Z^3]f\) we have \(v_1=2p-a_3,\ v(v_0)\ge-2,\ v(v_1)\ge-1\) and \(C=u_0+u_1G=-f(G)\). Direct multiplication gives
\begin{equation*}
\fitmath{.987\linewidth}{M_H=\begin{pmatrix}0&U\\ I&V_1\end{pmatrix},\qquad
 U=C(I+v_1E_{12}),\qquad
 V_1=\begin{pmatrix}v_0&u_1+v_1(v_0-n)\\v_1&v_0-pv_1+v_1^2\end{pmatrix}.}
\end{equation*}
The lower-right block of \(\beta\) is \(\left(\begin{smallmatrix}0&v_0-n\\1&v_1-p\end{smallmatrix}\right)\). The scaled monic quartic is irreducible modulo \(\pp\) and is coprime to the scaled quadratic reduction. Taking the resultant gives \(v(\det U)=-8\).

After inverse transpose in the dual quadratic variable the quartic argument is \(P_0(y)=\left(\begin{smallmatrix}0&I\\y&0\end{smallmatrix}\right)\). The identity
\(P_0(y)M_H=n_+(V_1 k^{-1})\diag(I,k),\qquad k=yU,\)
leaves the same lower-triangular cell for \(k\). Here the diagonal fixes the first vector, and the entries in its last block give the same row bounds. On this cell put \(d'=d-lv_1\). In the test argument \(y=k(I-v_1E_{12})C^{-1}\), the first two factors are an upper unipotent of entry \(-av_1/d'\) times the lower matrix with entries \((ad/d',l,d')\). The parameter \(d'\) lies in \(1+\pp\). After extracting the field and test endpoints the two Whittaker functions have combined additive exponent
\begin{equation*}
\fitmath{.987\linewidth}{S=\frac{v_1}{a}-\frac{(v_0-pv_1+v_1^2)l}{ad}+(v_0-n)l+(v_1-p)(d-1)+\frac{av_1}{d'}+nl+p(d'-1).}
\end{equation*}
It satisfies \(S\equiv2v_1\bmod\pp\). Indeed \((v_0-pv_1)l(1-(ad)^{-1})\in\pp\). Expanding the remaining unit inverses to first order gives \(lv_1^2\), which cancels \(-lv_1^2/(ad)\) modulo \(\pp\). This retains the possible nontrivial value of \(\psi(2\Tr_{L/F}\beta)\) when \(v_F(2)=1\).

Right translation \(y\mapsto yU\) preserves the quotient measure. The dual determinant weight is \(q^{-8s}\). The factor \(\omega_\tau(-1)^3\) in the functional equation cancels the scalar \(-1\) in \(C=-f(G)\). Consequently the centred factor for a character-type test is
\(w(\Pi\times\tau)=\Lambda(H^{-1})\lambda_\tau(f(G)^{-1})\psi(2v_1).\)
For the depth-zero test the second factor means the action of \(f(G)^{-1}\) on the chosen vector. In each case the entire functional-equation quotient is this value times \(q^{8(1/2-s)}\). The logarithmic additive character has conductor ideal \(\pp\), giving Artin conductor \(8+8=16\). See \cite[Theorem~2.7(iii), pp.~390--391]{JPSS}.

For the normalized Swan-one test write \(f(G)=A(1+zG)\). The even and odd parts of \(f\) give \(v(A)=-4,\ v(z)\ge1\). The central character is one. The opposite type evaluates on \(1+zG\) as \(\psi(-2z[t]/\varpi)=1\). Also \(H=\beta^2(1-[t]/(\varpi\beta^2))\). Evaluation of the level-one character, followed by the standard-factor formula, therefore gives
\begin{equation*}
\fitmath{.987\linewidth}{w(\Pi\times\tau_t)=w(\Pi)^2\Psi\!\left(\Tr_{k_4/k}(t/\bar u)\right).}
\end{equation*}
For an independent arithmetic calculation, restrict the test to
\(W_L\) by Proposition~\ref{prop:tamelabel}. In its physical
quadratic basis the frequency is \(-G\). Twisting by \(\xi\),
the ordinary group \(1+\varpi M_2(\OO_L)\) gives the single
Godement--Jacquet coset with centre \(\beta I-G\), since
\(\varpi(\beta I-G)\) is invertible over \(\OO_L\).
The test has trivial central character, and \(1-G/\beta\)
belongs to the first principal group of its ramified field.
Its ordinary phase is \(\psi_L(2[t]/(\varpi\beta))=1\).
Thus the factor is
\(\xi(\beta^2-[t]/\varpi)^{-1}\psi_L(2\beta)\), with
induction constant squared equal to one. This gives the same
answer by the ordinary law on \(U_L^1\).
A tame or unramified scalar twist of the test can instead be applied to the source. For a depth-zero quadratic test the nilpotent \(G\) gives \(f(G)=f(0)(1+zG)\), \(v(z)\ge1\), \(f(0)=N_{L/F}\beta\). The common answer is \(w(\Pi)^2\omega_\tau(N_{L/F}\beta^{-1})\). Indeed, on \(W_L\) a tame quadratic parameter splits into two tame characters. The two rank-one Tate factors contribute the product of their values on \(\beta^{-1}\).

For a twist-minimal Swan-two test let \(\zeta\) be the character of \(K^\times\) defining its rank-two parameter. The unramified-quadratic case of the explicit rank-two correspondence gives \(\zeta=\lambda_\tau|_{K^\times}\) times the unramified quadratic character. On restriction to \(W_L\) the two characters are the norm lifts of \(\zeta,\zeta^\sigma\). The linearizing coefficients of their products with \(\xi\) are \(\beta-B,\beta-B^\sigma\). Each has valuation \(-1\) by regularity of \(\bar u\). Their product is \(H\). The product of the two corresponding norm endpoints on \(K\), after identifying the conjugate embeddings, is \(f(B)\). This follows by multiplying \(B-\gamma\beta\) over \(\gamma\in\Gal(L/F)\). Both induction constants and both quartic rectifier signs cancel in pairs, and \(v_K(f(B))=-4\) kills the quadratic rectifier. The additive factors give \(\psi(2\Tr_{L/F}\beta-4\Tr_{K/F} B)=\psi(2v_1)\). This proves the same formula as the compact integral. A scalar-leading Swan-two test is a scalar twist of a quadratic test of depth below one. Moving that scalar to \(\Pi\) translates \(\bar u\) by an element of \(k\), preserving its degree four; its arithmetic candidate changes by the same twist. This covers all supercuspidal quadratic tests of Swan at most two. See \cite[\S\S19, 34]{BHGL2}.
\end{proof}

\begin{proposition}[Rank-two comparison at odd unramified depth]\label{calcs:C1.2}
Let \(\Pi\) and \(V\) be the normalized regular unramified quartic compact and Weil candidates of depth \(m=2j+1\), with degree-four leading residue. For every supercuspidal representation \(\tau\) of \(\GL_2(F)\), with rank-two parameter \(T\), the local Rankin--Selberg factor of \(\Pi\times\tau\) equals the Artin factor of \(V\otimes T\), for every spectral parameter and additive character. Both Euler factors are one.
\end{proposition}
\begin{proof}
\proofstep{1}{The two integral bases}\hypertarget{proofstep:2689033}{}
At integral scale we shall use the basis
\(1,Z,g(Z),Zg(Z)\) for a quadratic polynomial \(g\).
For a dominating ramified test of depth \(a-1/2\) we divide
the last two vectors by \(\varpi\). In the first basis both
determinant valuations are zero. In the second we shall undo
the change of the middle simple root before reading the
exponent. For tests of greater depth the reference representation
is the same in both calculations, with polynomial \(Z^4\).

\proofstep{2}{Quadratic comparison for regular unramified quartics}\hypertarget{proofstep:2690792}{}  Keep \(L,\beta,\Lambda,\Pi,\xi,V,m=2j+1\) as above, so the residue of \(\varpi^m\beta\) has degree four. The auxiliary rank-two representations are constructed by the local rank-two correspondence. For an unramified quadratic inducing field one uses the explicit rank-two type. For a ramified quadratic type the preceding principal-unit theorem identifies its character after restriction to \(W_L\), including for primitive parameters.

\proofstep{3}{Depth scaling and quadratic sign conventions}\hypertarget{proofstep:2691658}{}  Write \(\Xi=\Lambda|_{L^\times}\), \(\phi_\ell(y)=\psi_F(\varpi^{-\ell}y)\) and \(K_i^{(n)}=1+\pp_F^iM_n(\OO_F)\). At depth \(t\) of the quadratic test take \(\ell=m\) if \(t\le m\), and \(\ell=\lceil t\rceil\) if \(t>m\). Put \(\alpha=\varpi^\ell\beta\), \(f(Z)=N_{L/F}(Z-\alpha)\). The sign convention for the test uses a coefficient \(-\varpi^{-\ell}X\), and \(g(Z)=Z^2+pZ+n\) is the characteristic polynomial of \(X\). Denote by \(\lambda_\tau\) the scalar by which the indicated element of its quadratic type field acts. In the formulas below the element either belongs to a one-dimensional extended type or lies in \(F^\times U_E^1\), where the full type acts by a scalar. Set \(w_\ell(\cdot)=\varepsilon_F(1/2,\cdot,\phi_\ell)\). The two compact evaluations, with these scaled polynomials, are
\begin{equation*}
\fitmath{.987\linewidth}{\begin{aligned}
t\le m:\quad w_m(\Pi\times\tau)
 &=\Xi(g(\alpha))^{-1}\lambda_\tau(f(X))^{-1}
   \phi_m(2\Tr_{L/F}\alpha-4\Tr_{E/F}X),\\
t>m:\quad \frac{w_\ell(\Pi\times\tau)}{w_\ell(\tau)^4}
 &=\Xi(g(\alpha))^{-1}\lambda_\tau(f(X)/X^4)^{-1}
   \phi_\ell(2\Tr_{L/F}\alpha).
\end{aligned}}
\end{equation*}
In the first line a scalar twist of the test can first be transferred to the source. A character of depth at most \(m\) adds an \(F\)-scalar to the leading quartic residue and preserves its degree. The corresponding Weil character multiplies \(\xi\) by the norm pullback. In the second line \(X\ne0\), and \(f(X)/X^4\) is a principal unit in the quadratic field. The terms with coefficients \(2\) and \(4\) in these formulas must be kept in mixed characteristic.

\proofstep{4}{Direct and dual Rankin--Selberg integrals}\hypertarget{proofstep:2693352}{}  We use opposite Whittaker characters on the quartic and quadratic groups, and write \(r=(0,1)\), \(e_1=(1,0)^t\), \(P_0(y)=\left(\begin{smallmatrix}0&I\\y&0\end{smallmatrix}\right)\), \(n_+(Z)=\left(\begin{smallmatrix}I&Z\\0&I\end{smallmatrix}\right)\). The original integral uses \(W(\diag(y,I))W'(y)\) on \(N_2\backslash\GL_2\). The dual uses \(W(P_0(y)n_+(cr))W'(y)\), with the self-dual two-dimensional column measure. In these coordinates the weights are \(|\det y|^{s-1}\) and \(|\det y|^s\). With the alternate column \(y c\), its Jacobian reduces the exponent in the dual integral by one. The functional equation contributes \(\omega_\tau(-1)^3\). For fields or changes of basis requiring a weight on the middle simple root we make its central and measure corrections below. These are the two unequal-rank integrals in the characteristic-two part above. See \cite[Theorem~2.7(iii)]{JPSS}.

\proofstep{5}{Polynomial division in the companion basis}\hypertarget{proofstep:2694316}{}  First take the basis \((1,\alpha,\rho,\alpha\rho)\), where \(\rho=g(\alpha)\). Write \(A\) for multiplication by \(\alpha\), \(G=M_X\) in \((1,X)\), and \(R=M_\rho\). Divide \(f=g^2+(a_0+a_1Z)g+b_0+b_1Z\). Then \(a_1=-\Tr_{L/F}\alpha-2p\), \(p=-\Tr_{E/F}X\), and direct multiplication gives
\begin{equation*}
\fitmath{.987\linewidth}{R=\begin{pmatrix}0&C\\I&D\end{pmatrix},\quad
 S=-f(G),\quad C=S(I-a_1E_{12}),\quad D_{21}=-a_1,\quad
 A_{11}=G,\quad A_{21}=e_1r,\quad A_{12}=S e_1r.}
\end{equation*}
Indeed the first two columns of \(R\) are multiplication of \(1,\alpha\) by \(\rho\). The other columns come from \(\rho^2=-(a_0+a_1\alpha)\rho-(b_0+b_1\alpha)\) and \(\alpha^2=\rho-p\alpha-n\). When \(S\) is integral and invertible, the point \(P_0(C^{-1})R=n_+(D)\) has quartic Whittaker phase \(\phi_\ell(-a_1)\). Also \(C^{-1}=(I+a_1E_{12})S^{-1}\) contributes \(\phi_\ell(-a_1)\) on the opposite quadratic Whittaker function. Its central factor at \(-I_2\) cancels the sign in the functional equation. The two phases multiply to \(\phi_\ell(-2a_1)\).

\proofstep{6}{Unit determinant support}\hypertarget{proofstep:2695435}{}  Put \(k=\lceil\ell/2\rceil,\ b=\lfloor\ell/2\rfloor+1\). In each rank use the group \(H=(N\cap K_k)K_b\), with the respective generic character on its upper part and the characters \(\phi_\ell(\tr(A(u-I)))\), \(\phi_\ell(-\tr(G(u-I)))\) on \(K_b\). The upper Hessenberg matrices give agreement on the intersection, and \(k+b=\ell+1\) proves multiplicativity. Take normalized right eigenvectors for these characters. Assume \(S\in\GL_2(\OO_F)\). Moving a right upper block to the left in the original integral gives \(r y\equiv r\bmod\pp^b\). Put \(v=y^{-1}e_1\), \(\Delta=\det y\) and \(v^\perp=(-v_2,v_1)\). Comparing the left action of \(I+sE_{12}\) on the test with the right action of \(I+s\Delta vv^\perp\) gives \(\phi_\ell(s(1-\Delta v^\perp Gv))=1\) whenever the latter matrix is in \(K_b\). Here \(\Delta v\equiv e_1\bmod\pp^b\). Taking \(s/\Delta\in\pp^b\) yields \(\Delta\equiv1\bmod\pp^k\). Upper elimination puts \(y\) in \(N_2K_k\). If \(b=k+1\), its last residue digit \(I+\varpi^kY\) has \(Y_{21}=Y_{22}=0\). The opposite upper eigenlaw at \(K_k\), applied from both sides, gives \(\tr(\bar G[Y,E_{12}])=0\), hence \(Y_{11}=0\). The upper digit is removable. In both parities the ordinary integral is exactly \(\vol((N_2\cap K_b)\backslash K_b)>0\), with normalized vectors.

In the dual integral conjugate the right lower block \(I+\left(\begin{smallmatrix}0&0\\e_1l&0\end{smallmatrix}\right)\), \(l\in\pp^b\OO_F^2\), to the left. Its right phase is trivial since \(A_{12}e_1=0\). Its left phase is \(\phi_\ell(-lc)\). Indeed for \(C_0=cr,\ L=e_1l\) one has \(C_0L=0\) and
\[
 P_0(y)n_+(C_0)
 \begin{pmatrix}I&0\\L&I\end{pmatrix}
 n_+(-C_0)P_0(y)^{-1}
 =\begin{pmatrix}I-e_1(lc)r&Ly^{-1}\\0&I\end{pmatrix}.
\]
The middle simple-root entry vanishes, with no integrality
assumption on \(y\). Thus \(c\in\pp^k\OO_F^2\), where its
upper character is one. With \(c=0\), allowing a full lower block yields \(v\equiv S e_1\bmod\pp^k\) from \(A_{12}=S e_1r\). As \(S\) commutes with \(G\), the test identity with \(s\Delta\in\pp^b\) gives \(\Delta^{-1}\equiv v^\perp Gv\equiv\det S\bmod\pp^k\). Upper elimination gives \(y\in N_2 C^{-1}K_k\). Right translation by \(C\) takes this cell to \(N_2K_k\)
and preserves quotient measure. In the parametrization
\(y=C^{-1}k_2\) the stabilizer inside \(K_k\) is
\(C(N_2\cap K_k)C^{-1}\). One may average over the full
\(K_k\) with probability measure and multiply by the volume
of \(N_2\backslash N_2K_k\). Indeed \(C\) normalizes \(K_k\),
and the probability average is the pushforward of Haar
probability under \(k_2\mapsto C^{-1}k_2 C\), followed by the
quotient map and right translation by \(C^{-1}\). At odd \(\ell\), \(k=b\), and the self-dual volume of the column is one. At even \(\ell\), the column and the quotient at \(K_k\) are kept, with identical measures in the comparison below.

\proofstep{7}{Tests of depth at most \(m\)}\hypertarget{proofstep:2697808}{} Suppose the quadratic test has depth at most \(m\).  Remove a scalar test twist as above. A positive-depth twist-minimal \(\GL_2\) type is either unramified of integral depth \(s\) or ramified of depth \(s-\tfrac12\). Write \(E\) for its quadratic field and \(X_0=-\varpi^s\beta_\tau\). The basis \((1,X_0)\) is integral, with \(X_0\) a uniformizer in the ramified case. For depth zero take \(s=0\) and any residue generator of the unramified quadratic extension. Its trace character on \(K_1\) is trivial. The finite cuspidal representation has a Whittaker vector for the nontrivial residue character. Put \(X=\varpi^{m-s}X_0\). Its reduction as a companion matrix has characteristic polynomial of degree two, disjoint from the irreducible quartic reduction of \(f\). Consequently \(g(\alpha)\) and \(f(X)\) are units. The quartic basis above is integral, the quartic Whittaker vector on its inducing line has the stipulated right law, and \(R\) acts by \(\Xi(g(\alpha))\).

For the quadratic test change from \((1,X)\) to \((1,X_0)\) by \(\diag(1,\varpi^{m-s})\). In \(K_b\), factor a matrix as upper unipotent times lower triangular. The weighted lower factor lies in the ordinary trace subgroup of the true type. In the unramified case \(b\ge\lfloor s/2\rfloor+1\). In the ramified case its diagonals have valuation at least \(b\) after subtracting one, and its lower entry has valuation at least \(b+m-s\), so it belongs to \(1+\frP_\tau^s\). The upper term is evaluated by the left Whittaker character. Errors in multiplying the two linear terms have valuation at least \(2b=m+1\) in the scaled basis. Projection onto the prescribed \(K_b\)-character therefore retains value one at the identity. The unit \(f(X)\) normalizes the projector since it commutes with \(G\). At lower depth it belongs to \(F^\times U_E^1\). At equal twist-minimal depth the unramified odd-depth type is one-dimensional. Its scalar survives projection. The support and polynomial calculation now give the first displayed evaluation.

\proofstep{8}{Integral test depth \(h>m\)}\hypertarget{proofstep:2699839}{} Suppose the test has integral depth \(h>m\).  Set \(\ell=h,\ d=h-m\), and compare the source with the spherical principal series \(\Pi_{\rm pr}=1\boxplus1\boxplus1\boxplus1\). In the quartic polynomial basis the reference is the algebra \(F[Z]/Z^4\). Subscripts \(f\) and \(0\) distinguish the two polynomials \(f\) and \(Z^4\). The quadratic coefficient \(X\) is a unit. As \(f\equiv Z^4\bmod\pp\), both \(S_f,S_0\) are units and \(z=f(X)/X^4\) lies in the principal congruence group and in \(U_E^1\). The two bases have the same change \(P\) from \((1,Z,g(Z),Zg(Z))\) to monomials. It is upper unitriangular. On the source use the raw Whittaker function in \((1,\varpi^m\beta,(\varpi^m\beta)^2,(\varpi^m\beta)^3)\), transported through \(DP\), where \(D=\diag(1,\varpi^d,\varpi^{2d},\varpi^{3d})\). On the reference transport a spherical Whittaker function for an additive character of conductor \(\OO_F\) with successive weight \(h+1\). The raw functions have value one at the identity and the required left character. The field element \(R_f\) acts on the raw vector by \(\Xi(g(\alpha))\). The reference \(R_0\) acts by one, since the weighted \(g(J_4)\), for the nilpotent Jordan block \(J_4\), is the central unit \(n\) times an integral invertible matrix.

For a matrix \(y\in K_k^{(4)}\) factor \(P yP^{-1}=u l\) as upper unipotent times lower triangular. After weighting, \(l\) lies in the source group \(K_{j+1}\) since \(k\ge j+1\). Its law is the full trace character. The upper factor is evaluated by left equivariance. Thus the raw value is \(\phi_h(\tr(A_i(y-I)))\) multiplied by \(\phi_h(-\tr(A_i^{\rm mon}(u-I)(l-I)))\), where \(A_i^{\rm mon}\) is multiplication by \(Z\) in the monomial basis. The same expression holds for the spherical reference, since the trace of \(J_4(l-I)\) is zero. For odd \(h\) the last factor is one. For even \(h=2k\) it depends only on \((y-I)/\varpi^k\bmod\pp\), \(\bar P\) and \(\bar A_i^{\rm mon}\). The last matrix is the same nilpotent Jordan block for both sources. In particular one can project each raw function onto its ordinary and upper character on \(H\), using probability measure. The values at the identity stay one by the preceding lower calculation on \(K_b\) and left equivariance on \(N\cap K_k\).

For a twist-minimal test of integral depth \(h\) take the genuine unramified quadratic type. At even \(h=2k\), the action of \(1+\varpi^k tE_{11}\) changes the upper residue weight on \(1+\varpi^k xE_{12}\) by the nondegenerate character of \(t x\), since \(G_{21}=1\). Hence the required upper weight occurs. The intersection of the upper unipotent with the inducing group is its intersection with \(K_k\), by applying the group elements to \(e_1\). A vector and a functional on this upper weight with pairing one give the normalized Whittaker function in compact induction. At odd depth the inducing character supplies the vector directly.

For an integral-depth test with a scalar leading coefficient write \(\tau=\tau_0\otimes(\mu\circ\det)\), with \(\tau_0\) twist-minimal of depth strictly below \(h\). Choose \(s=\lceil d(\tau_0)\rceil\) and \(X_0\) as in the lower range. Put \(X=x_F+\varpi^{h-s}X_0\), where the unit \(x_F\) represents the negative ordinary coefficient of \(\mu\) for \(\phi_h\). In the depth-zero case use the chosen nonzero integral generator \(X_0\). In \((1,X_0)\) the change of basis from \((1,X)\) is \(\left(\begin{smallmatrix}1&x_F\\0&\varpi^{h-s}\end{smallmatrix}\right)\). For \(K_b\) use upper and lower factorization as before. One may first conjugate by the integral upper translation and then weight by \(\diag(1,\varpi^{h-s})\). Lower diagonals have depth \(b\) and the lower-left entry has depth \(b+h-s\), within the ordinary range of the true type of \(\tau_0\). The scalar twist has the correct determinant law since \(2b>h\). Projecting with the upper and ordinary characters again retains value one. The element \(z\) acts on the raw vector by \(\lambda_\tau(z)\), including \(\mu(N_{E/F}z)\). It preserves the test projector because it commutes with \(G\), is congruent to \(I\) modulo \(\pp\), and conjugation fixes the upper residue digit. For \(k_2\in K_k\), the difference \(B=z k_2 z^{-1}-k_2\) belongs to \(\pp^{k+1}\) and \(\tr(GB)=0\). Hence \(\tr(GB k_2^{-1})\in\pp^{2k+1}\), so the commutator has trivial ordinary character. The same argument applies to \(z\) for a twist-minimal test. This allows the test endpoint to be moved past the full middle digit.

In the two dual integrals put \(y=C_i^{-1}k_2\), \(k_2\in K_k\), after the left quotient. The column has trivial right upper character. In a term of the quartic projector with variable \(v\in H\), factor the argument as \(n_+(D_i)[R_i^{-1}\diag(k_2,I)vR_i]R_i^{-1}\). Extract the field value on the raw vector before averaging. The bracket is in \(K_k\) and has the same residue digit for both sources because \(R_f\equiv R_0\bmod\pp\). Cyclicity and \([A_i,R_i]=0\) reduce its linear trace to three terms. The first is \(\tr(G(k_2-I))\), the second is \(\tr(A_i(v-I))\), which cancels the projector character, and the product term depends only on the common residue matrices at even \(h\) and is trivial at odd \(h\). The nonlinear lower/upper factor in the preceding raw calculation is also common. No evaluation or division by an individual finite Gauss sum is needed. Thus the dual integrands agree after removal of the field values and the two upper phases. The ordinary integral is the same positive volume for both. Since \(-2(a_{1,f}-a_{1,0})=2\Tr_{L/F}\alpha\), multiplicativity for \(\Pi_{\rm pr}\times\tau\) gives the second displayed evaluation for all integral \(h>m\).

\proofstep{9}{Half-integral test depth \(a-\tfrac12>m\)}\hypertarget{proofstep:2705722}{} Suppose the test has half-integral depth \(a-\tfrac12>m\).  Here \(\ell=a,\ d=a-m\ge1\), the quadratic type field \(E/F\) is ramified, \(X=-\varpi^a\beta_\tau\) is a uniformizer, \(p\in\pp\) and \(v_F(n)=1\). Write \(w=(0,1)\) in rank two and \(w=(0,1,0,1)\) in rank four, and let \((\frP^u)_{ij}=\pp^{\lceil(u+w_j-w_i)/2\rceil}\). Take \(H_i=1+\frP^a\) in each rank. In the quartic bases \((1,Z,Z^2/\varpi,Z^3/\varpi)\) and \((1,Z,g(Z)/\varpi,Zg(Z)/\varpi)\) let \(P\) be the change to the first basis. Its off-diagonal entries are \(P_{13}=P_{24}=n/\varpi,\ P_{23}=p/\varpi,\ P_{34}=p\), so it and its inverse preserve the chain. To see that \(A\) lies in \(\frP^1\), observe that in the first basis its last column is \((-f_0/\varpi,-f_1/\varpi,-f_2,-f_3)^t\), with \(v_F(f_i)\ge(4-i)d\). Thus \(\phi_a(\tr(A(k-I)))\) is a character on \(H_4\), since \(\tr(\frP^{2a+1})\subset\pp^{a+1}\). The upper simple-root coefficients are \(1,\varpi,1\).

The physical weights on the source are \(0,d,2d-1,3d-1\). They are nondecreasing already at \(a=m+1\). After upper/lower factorization of \(PkP^{-1}\), every lower entry after subtracting the identity has valuation at least \(\lfloor a/2\rfloor\ge j+1\) after weighting. It therefore acts by the ordinary character of the original quartic type. The upper factor acts by its Whittaker character and their product error has trace in \(\pp^{a+1}\). This gives a normalized \(H_4\)-character projection. Now \(R=M_{g(\alpha)/\varpi}\) is a genuine field unit acting on the raw source by \(\Xi(g(\alpha)/\varpi)\). It normalizes \(H_4\) and its character because \(R=(A^2+pA+n)/\varpi\) belongs to the chain order, has unit determinant, and commutes with \(A\). For the spherical reference use \(F[Z]/Z^4\) in the divided
basis. Start with a Whittaker character of conductor ideal
\(\OO_F\), and use weights \(0,a+1,2a+1,3a+2\) on the
divided powers \(1,Z,Z^2/\varpi,Z^3/\varpi\). The successive
differences \(a+1,a,a+1\) give the three coefficients
\(1,\varpi,1\) for \(\phi_a\). The weighted lower factor
is integral with unit diagonal entries, and its trace against
the nilpotent multiplication matrix is zero.
The weighted \(g(Z)/\varpi\) is \(n/\varpi\) times an
integral lower unipotent, so has value one on the spherical
vector. This gives the same projection with value one at the
identity for the reference.
The test has a character on \(E^\times H_2\) and Whittaker support \(N_2E^\times H_2\). These facts eliminate the even-depth middle sum in this chart.

The signed polynomial calculation now has \(S=-f(G)/\varpi^2\), \(C=S(I-a_1E_{12})\), \(D_{21}=-a_1/\varpi\), \(A_{21}=\varpi e_1r\) and \(A_{12}=\varpi S e_1r\). Both \(S,C\) preserve the quadratic chain, since \(X^4/\varpi^2\) and \(f(X)/X^4\) are units and \(a_1\in\pp\). Write \(u=\lfloor a/2\rfloor,\ v=\lceil a/2\rceil\). The ordinary upper-block comparison forces \(ry-r\in(\pp^u,\pp^v)\). On the test support write \(y=M_e k_2\) modulo \(N_2\), \(k_2\in H_2\). For \(e=e_0+e_1'X\) the bottom row of \(M_e\) is \((e_1',e_0-pe_1')\), so the row condition gives \(e\in1+\pp_E^a\). This leaves \(N_2 H_2\) with constant product one.

In the dual integral the first-row lower block gives \(c\in\pp^{u+1}\oplus\pp^v\) by its left phase \(\phi_a(-lc)\), for \(l\in\pp^v\oplus\pp^{u+1}\). Its self-dual volume is one since
\(u+1+v=a+1\). The column is then an element of \(H_4\) with trivial character. The second row of an arbitrary lower block gives \(y^{-1}e_1-S e_1\in\pp^v\oplus\pp^u=\pp_E^a\) in \((1,X)\). The test support now gives \(e^{-1}\equiv S\cdot1\bmod\pp_E^a\) and \(y\in N_2 C^{-1}H_2\). The endpoint has phase \(\phi_a(-2a_1)\), including both upper characters. The ordinary and dual cells have identical volumes for the actual and reference polynomials. In returning to the ordinary Whittaker character, conjugate by \(B=\diag(I_2,\varpi I_2)\). The identity \(B P_0(y)n_+(cr)B^{-1}=\varpi^{-1}P_0(\varpi^2y)n_+(\varpi^{-1}cr)\) retains the additional factor \(\omega_\Pi(\varpi)^{-1}\) in the ratio to the principal series. All test, Jacobian and spectral factors in this change are common to the two sources. Thus \(\omega_\Pi(\varpi)^{-1}\Xi(g(\alpha)/\varpi)^{-1}=\Xi(g(\alpha))^{-1}\). This proves the second evaluation at every half-integral test depth above \(m\).

\proofstep{10}{Comparison with the Weil parameter}\hypertarget{proofstep:2709519}{}  Inductivity gives \(\varepsilon_F(V\otimes T)=\lambda_{L/F}^2\varepsilon_L(\xi\otimes T|_{W_L})\), with \(\lambda_{L/F}^2=1\) for unramified quartic \(L/F\). If the quadratic test has unramified inducing field \(E\subset L\), its restriction is the sum of the norm lifts of its two inducing characters. At \(t\le m\), the Tate integral for each uses the unit \(A_i=\alpha-X_i\), for the two conjugates \(X_i\) of \(X\). Its ordinary additive character on \(1+\pp_L^b\) is \(\phi_{m,L}(A_i y)\), where \(\phi_{\ell,L}=\phi_\ell\circ\Tr_{L/F}\). With conductor \(\pp_L^{2b}\) the self-dual integral on the dual side is the single coset \(A_i(1+\pp_L^b)\). Multiplication gives \(\Xi(g(\alpha))^{-1}\), the test character at \(f(X)^{-1}\), and phase \(\phi_m(2\Tr\alpha-4\Tr X)\). For \(t<m\) the test endpoint belongs to \(F^\times U_E^1\), where the rank-two central and simple characters give precisely the inducing-character value. For \(t=m\) the odd-depth unramified-quadratic type has only the unramified rectifier, which is trivial at this unit.

If the lower-depth test is a ramified quadratic type with field \(E\), put \(D=EL\). Its rank-two parameter stays irreducible on \(W_L\). If unramified restriction split it, its inertia restriction would split into a Frobenius pair and it would be induced from the unramified quadratic field, giving integral depth. We use its true lifted \(\GL_2(L)\) type on \(D\), with the same matrix coefficient parameter and principal-unit law \(\lambda_{\tau,L}|_{U_D^1}=(\lambda_\tau\circ N_{D/E})|_{U_D^1}\). Its central character is \(\omega_\tau\circ N_{L/F}\). The ordinary group contains \(K_b^{(2)}(\OO_L)\) in the physical basis \((1,X_0)\), since \(s\le m\). In the standard Godement--Jacquet integral on this group the dual coset is \((\alpha-X)K_b^{(2)}\), a matrix unit times the group. The determinant is \(g(\alpha)\), the trace is \(2\alpha-\Tr_{E/F}X\), and \(X/\alpha\in\pp_D\). Taking the norm of \(1-X/\alpha\) and applying the central character at \(\alpha\) gives \(\lambda_{\tau,L}((\alpha-X)^{-1})=\lambda_\tau(f(X)^{-1})\). This is exactly the first compact evaluation, including its additive phase. The local unramified lifting theorem for the quadratic tests supplies the field character here for both dihedral and primitive parameters.

For integral \(h>m\), compare the lifted standard factors for \(T|_{W_L}\) with and without \(\xi\). In the ramified irreducible case their Godement--Jacquet dual shells in the physical quadratic lattice are \((\alpha-X)K_k^{(2)}\) and \((-X)K_k^{(2)}\). Both initial Schwartz functions are supported on \(K_b^{(2)}\), with inverse ordinary trace character and a type coefficient normalized at one. Their original integrals have the same positive volume. In the two dual integrals, for \(Y\in\pp_L^k M_2(\OO_L)\) one has \(\xi(\det(1+Y))=\phi_{h,L}(\alpha\tr Y)\), because \(2k>m\) and \(k\ge j+1\). This cancels the difference of the Fourier phases exactly, even at the even-depth middle digit. The endpoint ratio \(1-\alpha/X\) belongs to \(U_D^1\), acts scalarly on the type, and has norm \(f(X)/X^4\) in \(E\). For a scalar-twisted test its norm character includes the twist by \(\mu\). In the split case the same computation uses two Tate integrals. The products of the two determinant terms and of the test-character terms are \(g(\alpha)\) and the character at \(f(X)/X^4\), respectively. The two trace phases give \(\phi_h(2\Tr_{L/F}\alpha)\). Induction of the restricted test is its sum of four unramified twists. Their epsilon product divided by \(w_h(\tau)^4\) has sign \(+1\) since \(a_F(T)=2(h+1)\) is even. Also \(g(\alpha)\) is a unit, so the rectifier in \(\xi\) is trivial. This gives the second compact evaluation for all integral \(h>m\).

For \(a-\tfrac12>m\) take the two Godement--Jacquet integrals over \(L\) with initial group \(1+\frP_D^a\) in the chain order of \(\End_L(D)\). The annihilator of \(\frP_D^a\) for the pairing \(\phi_{a,L}\circ\tr\) is \(\frP_D^{a+1}\), by the two-by-two entry valuations. The two dual shells are therefore the cosets \((\alpha-X)(1+\frP_D^a)\) and \((-X)(1+\frP_D^a)\), each translated by a \(D\)-uniformizer. For \(Y\in\frP_D^a\), \(v_L(\tr Y)\ge\lceil a/2\rceil\) and \(v_L(\det Y)\ge a>m\), so the same determinant linearization cancels the extra Fourier phase. Here \(v_D(\alpha/X)=2(a-m)-1>0\), so only the principal-unit lift is used at \(1-\alpha/X\). The two signs can be seen separately. Induction of \(T|_{W_L}\) gives the sign \((-1)^{a_F(T)+2n(\phi_a)}=-1\) in its ratio to \(w_a(\tau)^4\), since \(a_F(T)=2a+1\). Also \(v_L(g(\alpha))=1\), so the unramified quadratic rectifier in \(\xi(g(\alpha))\) contributes \(-1\). They cancel. This proves the same ratio as the half-integral compact calculation.

\proofstep{11}{Spectral parameter, additive character and uniqueness}\hypertarget{proofstep:2714569}{}  At unequal breaks the tensor has the larger break. At equal break \(m\) the four restrictions of the conjugates of \(\xi\) to the last ramification quotient are distinct and form one Frobenius orbit. A rank-two representation cannot contain one inverse member, since it would contain the entire orbit. Thus the Artin conductor is \(8(1+\max(m,t))\) and there are no inertia invariants. On the automorphic side unequal ranks give trivial Euler factors.
Keep the spectral variable in step~4. For the unit cells in
step~6 both determinants are units, so the quotient at
\(\phi_\ell\) is constant in that variable. In step~9 the direct
cell still has unit determinant. In the dual integral
\(\varpi^2y\) has unit determinant, hence
\(|\det y|^s=q^{4s}\). All other changes of measure are independent
of \(s\). The ordinary integral is nonzero in either case.
Returning from \(\phi_\ell\) to \(\psi_F\) contributes
\(8\ell\) to the exponent of \(q^{1/2-s}\), giving \(8\ell\)
in the first chart and \(8a-4\) in the second. Thus the
automorphic Swan is \(8\max(m,t)\) directly. This argument
also applies with the even-depth projections below whenever
the two cells have these same determinant valuations.
Changes of additive character have the same determinant multiplier on both sides. Multiplicativity gives the remaining generic tests of ranks at most two, and the local converse theorem gives uniqueness of the generic representation for each candidate. See \cite[Theorem~1.3]{JL} for uniqueness.

Conversely, every character \(\xi\) of \(L^\times\) of odd Swan \(m\) whose top residue has degree four gives the indicated type. Choose its ordinary coefficient on \(U_L^{j+1}\) by trace duality and extend the two agreeing characters on \(L^\times\) and \(K_{j+1}\) to \(J\). Changing the coefficient within its dual-lattice coset leaves this type unchanged. The labels on each side are taken modulo residue Frobenius. On the group side, conjugacy of extended maximal simple types reduces this assertion to the normalizer of \(J\). The only lattice class fixed by \(J/F^\times\) is that of \(\OO_L\). A lattice stable under \(\OO_L^\times\) is a fractional \(\OO_L\)-ideal, and \(L/F\) is unramified. Modulo the centre the normalizer is consequently integral. Modulo \(\pp^{j+1}\) it normalizes the unramified algebra generated by its units. Such a normalizer is a multiplication unit followed by an automorphism of the unramified algebra, hence a Frobenius power. This is the local bijection for this family. See \cite[\S\S6.2, 8.4]{BK}.

\proofstep{12}{Even quartic depth, tests of greater depth}\hypertarget{proofstep:2716845}{}  The second displayed evaluation also holds for \(m=2j>0\) with the same degree-four leading residue and every \(t>m\). Let \(\Xi\) denote the scalar character of the true maximal simple type on \(F^\times U_L^1\). Take any extension of \(\delta\,\Xi\) to \(L^\times\) for the proposed Weil character. Only these prescribed values enter this range. In the physical monomial basis, a normalized source vector is obtained from the Heisenberg type. The six strictly upper residue directions are isotropic for \(\tr(\bar A[B,C])\), have zero intersection with its radical \(k_L\), and are Lagrangian in \(M_4(k_F)/k_L\). Conjugation realizes all upper weights extending the ordinary one. Since an upper unipotent in \(L^\times K_j\) fixes \(e_1\), its field component is in \(1+\pp_L^j\). A vector and functional on the matching upper weight therefore give Whittaker value one. For integral \(t>m\), the weighted lower factors are in the scalar ordinary subgroup \(K_{j+1}\), since \(\lceil t/2\rceil\ge j+1\). Also \(g(\alpha)\in n U_L^1\), so the extracted raw field value is scalar on the full type. In the half-integral chart \(g(\alpha)/\varpi\in(n/\varpi)U_L^1\). If \(a\ge m+2\) all lower entries after weighting belong to \(K_{j+1}\). At \(a=m+1=2j+1\), an entry of chain valuation permitting only \(j\) ordinary powers of \(\varpi\) has \(w_i=1,w_{i'}=0\) in a strict lower position \((i,i')\). Each such position gains at least one power from the weights \((0,1,1,2)\). The lower factors again lie in \(K_{j+1}\). On the arithmetic side \(\lceil a/2\rceil\ge j+1\) for the determinant linearization, and the same inequalities hold in the integral charts. All remaining integral, unit-norm and sign comparisons above apply. These deeper tests do not distinguish the possible residual tame extensions of \(\delta\,\Xi\).
\end{proof}

\subsection{The even-depth comparison}

\begin{proposition}[The correspondence at even unramified depth]\label{calcs:C1.3}
For every even depth \(m=2j\ge2\), the regular unramified quartic family admits a local bijection preserving the central character and all rank-one and rank-two local factors. The normalized field character is determined up to residue Frobenius conjugacy, with its full finite field action retained.
\end{proposition}
\begin{proof}[Reduction to finite sums]
\proofstep{1}{The two middle quotients}\hypertarget{proofstep:2719173}{}
At \(m=2j\) we must retain the degree-\(j\) quotient on each
side of the integral. We first identify the action on this quotient
and compute the two finite sums for a regular quadratic test.
The action of a field endpoint is needed even when its residue
belongs to a proper subfield.

\proofstep{2}{Finite Heisenberg representation of the middle quotient}\hypertarget{proofstep:2719503}{}  Write \(B\) for the integral ordinary frequency, signed according to the Whittaker character, in rank \(n=4\) or 2. Its residue is regular elliptic. For the actual simple type \(\Lambda_n\) and \(Y\in M_n(k)\), set
\begin{equation*}
\fitmath{.987\linewidth}{\mathcal T_B(Y)=
  \phi_m(-\varpi^j\tr(B\widetilde Y))\,
                 \Lambda_n(1+\varpi^j\widetilde Y),\qquad
\mathcal T_B(Y)\mathcal T_B(Z)=
  \bar\psi(\tr(\bar B YZ))\,\mathcal T_B(Y+Z).}
\end{equation*}
Here \(\bar\psi\) is the residue character of \(\psi_F\). The ordinary trace law on \(K_{j+1}\) proves independence of the lifts, since \(j+(j+1)=m+1\). The commutator radical is \(k_n=k[\bar B]\). The scalar on it is the function \(r_B(t)=\lambda_n(1+\varpi^j\widetilde t)\phi_{m,n}(-\varpi^jB\widetilde t)\), where \(\lambda_n\) is the principal-unit scalar of the type, \(\phi_{m,n}=\phi_m\circ\Tr\), and the lift is in the unramified field. The twisted group algebra with this fixed radical character is a full matrix algebra. Its unique irreducible module has dimension \(q^{n(n-1)/2}\). Equivalently this is finite Stone--von Neumann for the nondegenerate quotient. The function \(r_B\) retains fourth roots of unity, since \(r_B(t)^2=\bar\psi(\Tr(\bar B t^2))\) in characteristic two.

For a unit \(e\) of the degree-\(n\) unramified field, write \(\Lambda_n(e)=\lambda_n^\circ(e)\mathcal D_B(\bar e)\). On principal units \(\lambda_n^\circ\) is their scalar. On Teichm\"uller units it is characterized by \(\lambda_n^\circ(e)^{\dim\Lambda_n}=\det\Lambda_n(e)\). The coprime orders of \(\dim\Lambda_n\) and \(k_n^\times\) give existence and uniqueness. Thus \(\mathcal D_B\) implements conjugation on \(\mathcal T_B\) and has determinant one. Any two such actions differ by a torus character, whose order would divide \(\dim\Lambda_n\), so the action is determined by the finite data. This also covers torus elements in a proper subfield. In the indicated Hessenberg basis the strictly upper matrices are isotropic. Their intersection with the field radical is zero because a strictly upper matrix is nilpotent and the radical is a field acting by multiplication. Their images form a Lagrangian by dimension. The ordinary Whittaker weight is their trivial weight for \(\mathcal T_B\), since their strictly upper products have zero trace against \(\bar B\). Its line and dual functional with pairing one are consequently fixed up to inverse scalars. In rank two the usual unramified-quadratic type uses this same finite normalization on units. On the odd cyclic quotient \(k_2^\times/k^\times\) its normalized extension has the regular character minus the trivial character, hence determinant one. For the quadratic normalization, see \cite[\S19.4]{BHGL2}.

\proofstep{3}{Equal-depth supercuspidal tests with regular quadratic residue}\hypertarget{proofstep:2722435}{} Consider an equal-depth supercuspidal test with regular quadratic residue.  We use the integral polynomial basis above with \(\ell=m\), \(k=j\), \(b=j+1\), frequencies \(A,-G\) and \(\bar g\) irreducible quadratic. The two support calculations apply without alteration. Parametrize the dual cell by \(y=C^{-1}k_2,\ k_2\in K_j^{(2)}\). The full column integral contributes its self-dual volume, and the original integral is the same nonzero quotient volume as above. At the dual point the type coefficients are evaluated on \(R^{-1}\diag(k_2,I)\) and \(S^{-1}k_2\), after the two upper phases. Remove \(\lambda_4^\circ(g(\alpha))^{-1}\lambda_2^\circ(f(X))^{-1}\phi_m(-2a_1)\). The central sign at \(-I_2\) has already canceled. The residual summands are matrix coefficients of \(\mathcal D_A(\overline{g(\alpha)})^{-1}\mathcal T_A(\diag(Y,0))\) and \(\mathcal D_{-G}(\overline{f(X)})^{-1}\mathcal T_{-G}(Y)\), with \(Y=\overline{\varpi^{-j}(k_2-I)}\). The two linear trace phases cancel because \(A_{11}=G\). The left upper quotient, the determinant-unit condition, the column volume and the normalized ordinary volume depend just on \(q\). In particular the residual value is identical over all dyadic local fields with the same \(\bar A,\bar G,r_A,r_{-G},\bar\psi\), including when \(\overline{g(\alpha)}\in k_2\).

The two Tate integrals over \(L\) give a second residue-field expression. For each conjugate \(X_i\), the ordinary coefficient is \(\alpha-X_i\), a unit. After factoring the two field values and the additive value at this unit, the middle summand for \(z\in k_4\) is the inverse of the refinement
\begin{equation*}
\fitmath{.987\linewidth}{r_A(z)\;
r_{-X_i}\!\left(\Tr_{k_4/k_2}z\right)\;
\bar\psi_{k_2}\!\left(-\bar X_i\,N_{k_4/k_2}z\right).}
\end{equation*}
Indeed \(N(1+\varpi^j y)=1+\varpi^j\Tr y+\varpi^{2j}Ny\), and terms of valuation \(3j\) are invisible. The product of the two Tate endpoints is \(\xi(g(\alpha))^{-1}\eta(f(X))^{-1}\phi_m(-2a_1)\), where \(\eta\) is the rank-two inducing Weil character. The remaining Tate measures depend only on \(q\). The ratio of the two displays of endpoint characters depends only on the restrictions of their quotients to residue units. The endpoint trace is evaluated exactly in each field before passing to the residue-field sum.

We have reduced the equal-depth comparison to these two finite
expressions. The next lemma compares them, together with the
corresponding sum for a scalar test.
\end{proof}

\begin{lemma}[Finite comparison at even unramified depth]\label{calcs:C1.4}\label{calc:255yd}
In residue characteristic two, normalize the even-depth regular unramified quartic field character by \(\lambda_4^\circ\) on all units and by \(-\omega_\Pi(\varpi)\) on the uniformizer. This normalization gives the standard-factor comparison and the two middle-factor comparisons over the given field, including quadratic endpoints and residue field \(\mathbf F_2\).
\end{lemma}
\begin{proof}
We use the \hyperlink{proofstep:2719503}{finite representation}
and the \hyperlink{proofstep:2722435}{two integral reductions}
just obtained. On the residue torus, \(\lambda_4^\circ\) is the
unique root of the type determinant specified by that construction.
The same convention in rank two is the usual one. On scalar units the normalized torus acts trivially. This gives the central restriction, and twisting by \(\chi\circ\det\) multiplies the field character by \(\chi\circ N\), directly by the scalar and determinant definitions, as long as the leading degree stays four.

\proofstep{1}{Finite action and standard factor}\hypertarget{proofstep:2733707}{}  Put \(D_C=\mathcal T_A,\ S_C=\mathcal D_A,\ C=\bar A=M_c,\ h_c=r_A^{-1}\). We keep the same notation with \(a\in k_2\setminus k\) for the quadratic frequency (residual minus equals plus). Write \(\Psi_i=\Psi\circ\Tr_{k_i/k}\). Thus
\begin{equation*}
\fitmath{.987\linewidth}{D_C(Y)D_C(Z)=\Psi(\tr CYZ)D_C(Y+Z),\quad
 D_C(M_x)=h_c(x)^{-1},\quad
 h_c(x+y)=h_c(x)h_c(y)\Psi_4(cxy).}
\end{equation*}
On \(V=\bigoplus_{i=1}^3 k_4\varphi^i\), \(\varphi(x)=x^q\), the trace of the implementing operator \(S_C(w)\) for a nonscalar unit is \(-1\) for degree four and \(q^2\) for degree two. Indeed the first and third summands are paired, with permutation action on functions on \(k_4\) of trace one. The second gives a plane over \(k_2\), with norm-one torus acting via \(w/w^{q^2}\). On a plane over a field of order \(Q\) the normalized torus action has dimension \(Q\) and trace of absolute value one off the identity, by taking the trace on its endomorphisms in the displacement basis. Character orthogonality thus gives \(Q\) distinct constituents among \(Q+1\). Determinant one omits exactly the trivial character since the torus has odd order. This proves both trace statements and the quadratic version. Tensor products preserve this normalization.

For a scalar twist \(\mu\) of depth at most \(m\), write
\(\mu(1+x)=\phi_m(zx)\) on \(\pp^{j+1}\), \(z\in\OO_F\).
Replace \(B\) by \(B+zI\), still regular. With
\(r_\mu(u)=\mu(1+\varpi^j\widetilde u)\phi_m(-z\varpi^j\widetilde u)\),
the twisted middle operator is
\[
 \mathcal T_B(Y)\,r_\mu(\tr Y)\,\bar\psi(\bar z e_2(Y)).
\]
Indeed \(2j+1>m\) gives lift independence, and \(3j>m\)
leaves just the trace and the sum \(e_2\) of principal minors of
order two in the determinant. Both factors are one on strictly
upper matrices and give the norm twist on the radical. The determinant
root on Teichm\"uller units multiplies by \(\mu\circ N\) of odd
residue order, leaving the torus action unchanged. The centre gives
the same norm twist at the uniformizer. Use these data below. The middle operator \(W=\sum_{Y\in V}D_C(Y)^*\) satisfies \(D_C(Z)W=W D_C(C^{-1}ZC)\) by the displayed product law and cyclic trace. Thus \(WS_C(c)^{-1}\) is scalar, equal to \(q^6/\tr S_C(c)=-q^6\) by taking the trace of \(W\). The field complement contributes \(\sum_x h_c(x)\) since the cross traces vanish. With the matrix Fourier volume \(q^{-8}\) the result is \(-q^{-2}\sum_x h_c(x)\), exactly the Tate integral with the unramified induction sign at conductor ideal \(\pp\). All field endpoints here are the units at the scaled character \(\phi_m\). For scalar depth \(h>m\) the ordinary two-shell argument applies
since \(\lceil h/2\rceil\ge j+1\). The noncentral part of the
field endpoint is then a principal unit acting by a scalar.

\proofstep{2}{One Fourier coefficient for the pair}\hypertarget{proofstep:2735806}{}  We use \(g,\Phi\) for the residual minimal polynomials of \(a,c\), \(\rho=g(c),\ B=\Phi(a)\), \(C\) written in \(1,c,\rho,c\rho\) and \(G=M_a\) in \(1,a\). Put
\begin{equation*}
\fitmath{.987\linewidth}{R=M_\rho,\quad P_0(H)=\begin{pmatrix}0&I\\H&0\end{pmatrix},\qquad
 N=P_0(M_B^{-1})R,\qquad Z(Y)=N^{-1}\diag(0,Y)N .}
\end{equation*}
Write brackets for the matrix coefficient on the unit upper-fixed vector of the finite representation. Removing the common actual field values and additive phase in the integral chart gives
\begin{equation*}
\fitmath{.987\linewidth}{A_*=\sum_{Y\in M_2(k)}
 \langle D_C(Z(Y))S_C(\rho)^{-1}\rangle
 \langle D_G(Y)S_G(B)^{-1}\rangle .}
\end{equation*}
Indeed replace the old right increment by the left increment \(Y=\Ad(M_B^{-1})Y_{\rm old}\) after removing the upper factor from the quadratic endpoint. Indeed \(Z(Y)=R^{-1}\diag(Y_{\rm old},0)R\), so the change follows directly by covariance. In the normalization \(\phi_{2j}\) one copy of \(\pp^{j+1}\) has volume \(q^{-1/2}\). The two-dimensional column of grade \(j\) has self-dual volume \(q\) for \(m=2j\). The quotient by the last upper digit contributes \(q^{-1}\) when summing over all \(Y\). The original integral has only the ordinary volume, since the last row condition on the middle digit intersects \(k_2+\mathfrak n_2\) in \(\mathfrak n_2\), where \(\mathfrak n_i\) denotes strictly upper matrices. Thus the indicated sum has no further normalization and one may equally sum over lower triangular \(Y\) with multiplier \(q\). On the Tate side, with trace and norm from \(k_4\) to \(k_2\), the corresponding factor is
\begin{equation*}
\fitmath{.987\linewidth}{W_*=q^{-4}\sum_{x,y\in k_4}h_c(x)h_c(y)
 h_a(\Tr x)h_a((\Tr y)^q)
 \Psi_2(aNx+a^qNy).}
\end{equation*}
These two expressions are the finite identity of
Lemma~\ref{lem:even-degree-four-comparison}. We check its normalization
over the present field. The mixed-characteristic operators have the
cocycle \eqref{eq:even-nonmatching-9}, complete radical values
\(h_c(x)^{-1},h_a(u)^{-1}\), and the same determinant-one action
of the odd residue tori. Their strictly upper spaces are Lagrangians.
Finite Stone--von Neumann uniqueness therefore identifies their
irreducible modules and normalized upper vectors with those in that
lemma. Here \(h_c=r_A^{-1}\) and \(h_a=r_{-G}^{-1}\): the negative
quadratic frequency is kept in its refinement, although its
residue is \(a\).

The left-increment substitution above gives precisely the operator
\(Z(Y)\) in \eqref{eq:even-nonmatching-20}. The column factor \(q\)
and the upper-quotient factor \(q^{-1}\) have already canceled, so
\(A_*\) is the unnormalized finite sum of that lemma. The two actual
Tate norm expansions give exactly \eqref{eq:even-nonmatching-37},
so \(W_*\) is its arithmetic sum for these same refinements.
The finite Fourier-coefficient calculation
\eqref{eq:even-nonmatching-43}--\eqref{eq:even-nonmatching-67}
proves \(A_*=W_*\), including its sign: its coefficient has modulus
\(q^{-2}\), and the compact computation includes both scalar
quadratic endpoints and degree-two quartic endpoints.

All terms involving \(2\) and \(4\), the principal-unit field values,
and the uniformizer signs were evaluated before passing to these
finite sums. Thus the identity applies to the present raw additive
character and to every refinement it induces. It also includes
\(k=\mathbf F_2\). Together with the standard-factor calculation
above, this fixes the normalized field label and both middle
factors over \(F\).
\end{proof}

\begin{proof}[Completion of the proof of Proposition~\ref{calcs:C1.3}]
\proofstep{4}{Tame label, scalar tests and covariance}\hypertarget{proofstep:2724790}{}
Choose the field character of Lemma~\ref{calcs:C1.4}. That lemma
gives every scalar comparison and the regular equal-depth comparison,
including the finite signs. The determinant prescription gives scalar
covariance whenever the leading residue remains regular of degree four.

The tame component is independent of the auxiliary choices. Two possible labels differ by a tame character \(\nu\) trivial on the uniformizer and on \(k^\times\). The scalar comparison forces \(\nu(\bar\alpha-a)=1\) for every \(a\in k\). The equal-depth quadratic tests force \(\nu(g(\bar\alpha))=1\) for every monic irreducible quadratic \(g\), because a tame change multiplies the nonzero Tate factor by its value at precisely that endpoint. For \(u\in k_4^\times\), the spaces \(\langle1,\bar\alpha,\bar\alpha^2\rangle_k\) and \(u\langle1,\bar\alpha\rangle_k\) intersect nontrivially by dimension. Thus \(u=P(\bar\alpha)/Q(\bar\alpha)\) with \(\deg P\le2,\deg Q\le1\). Factoring these polynomials proves \(\nu=1\), including for \(k=\mathbf F_2\). In particular scalar-leading quadratic tests of depth \(m\) reduce to lower-depth tests.

\proofstep{5}{Quadratic tests of depth \(t<m\)}\hypertarget{proofstep:2726149}{} Suppose the quadratic test has depth \(t<m\).  After the scalar reduction, compare the true test with the spherical \(1\boxplus1\) on \(\GL_2\), keeping the quartic source fixed. We use \(\ell=m\), \(X=\varpi^{m-s}X_0\) as in the lower-depth construction. Now \(\bar g=Z^2\) even when \(s=m\) and \(X_0\) is a ramified uniformizer. For the reference use \(g_0=Z^2\) and the nilpotent companion. The normalized result is
\begin{equation*}
\fitmath{.987\linewidth}{\frac{w_m(\Pi\times\tau)}{w_m(\Pi)^2}
 =\lambda_4^\circ\!\left(\frac{\alpha^2}{g(\alpha)}\right)
   \lambda_\tau(f(X))^{-1}\phi_m(-4\Tr_{E/F}X).}
\end{equation*}
Here \(\alpha^2/g(\alpha)\in U_L^1\) and \(f(X)\in F^\times U_E^1\). For \(i=g,g_0\) use the same \(k_2=1+B\in K_j\) in the two dual cells \(y=C_i^{-1}k_2\). Since \(\bar g=\bar g_0=Z^2\), the changes to powers are upper
unitriangular and congruent modulo \(\pp\). After the exact traces
are removed, lift independence of \(\mathcal T_B\) gives the same
middle operator in the physical basis and hence the same upper
line and dual. The field operators at \(g(\alpha)^{-1}\) and \(\alpha^{-2}\) differ by the principal-unit scalar above. Retain the full common operator at \(\alpha^{-2}\). On \(\diag(1+B,I)\) the normalized finite coefficient is the same in both bases. Its ordinary phase is \(\phi_m(\tr(G_iB))\), since \((A_i)_{11}=G_i\).

For the raw quadratic Whittaker vector put \(1+B=u(d)L_B\) with \(L_B\) lower triangular and \(d=B_{12}/(1+B_{22})\). In the weighted quadratic basis \(L_B\) belongs to the ordinary subgroup. Indeed \(j\ge\lfloor s/2\rfloor+1\) for every lower unramified depth \(s\). For a ramified depth \(s-\tfrac12\), the diagonal entries after subtracting one are in \(\pp^j\), and the lower-left entry is in \(\pp^{j+m-s}\). These bounds place the error in the chain ideal \(\frP_\tau^s\), including \(s=m\). For the spherical reference use its Whittaker vector for a character trivial on \(\OO_F\), scaled to \(\phi_m\) by diagonal conjugation so that integral lower triangular matrices with unit diagonal entries fix it. In the negative Whittaker convention the actual raw value is \(\phi_m(-d-\tr(G_i(L_B-I)))\). The same expression gives the reference value since \(\tr(J_2(L_B-I))=0\). Dividing by \(\phi_m(-\tr(G_iB))\) leaves \(\bar\psi(Y_{12}Y_{22})\), where \(Y=\overline{\varpi^{-j}B}\). Indeed \(B=L_B-I+dE_{12}+dE_{12}(L_B-I)\) and \(\bar G_i=J_2=E_{21}\).

Evaluate the unit \(f(G_i)^{-1}\) in each term of the quadratic ordinary projector. Conjugate \((1+B)(1+H)\) by that unit to move the field action to the right, where the true vector has scalar \(\lambda_\tau(f(X))^{-1}\). The reference is fixed by its central unit and integral lower unipotent factor. The conjugation preserves the exact ordinary trace because \(f(G_i)\) commutes with \(G_i\). The projector character removes its linear term in \(H\). The cross term is \(\bar\psi(-\tr(J_2Y\bar H_j))\), with \(\bar H_j=\overline{\varpi^{-j}H}\). The raw quadratic factor just computed uses the two entries of \(\bar f(J_2)^{-1}(Y+\bar H_j)\bar f(J_2)\). All these terms agree pointwise for the true and reference tests. The term \(\phi_m(-\tr(G_i B))\) cancels the quartic trace. Finally \(-2a_1+2f_3=4p=-4\Tr_{E/F}X\). Taking the two signed functional equations and their nonzero ordinary integrals gives the displayed ratio.

For an unramified inducing field the arithmetic verification compares each Tate integral with the one for \(\xi\). The pullback of the lower test character is linear on \(U_L^j\) since its depth is less than \(2j\). The difference of Fourier phases cancels this character pointwise. For a ramified quadratic type compare the two rank-two Godement--Jacquet integrals over \(L\) using \(1+\frP_D^{m+1}\) in the hereditary order of \(D=EL\). The reference over \(L\) is the spherical
\(1\boxplus1\) twisted by \(\xi\circ\det\), with standard factor
\(w_{m,L}(\xi)^2\), where \(w_{m,L}\) uses \(\phi_{m,L}\).
On the initial group the scalar twist is ordinary because
the trace of the increment has depth at least \(j+1\)
and its determinant has depth at least \(m+1\).
For \(\phi_{m,L}\) the additive annihilator of \(\frP_D^{m+1}\) is \(\frP_D^m\), so the two dual shells have common unit group \(1+\frP_D^m\). This lies in the ordinary subgroup of the true test even at \(t=m-\tfrac12\). Since \(X\in\frP_D^1\), the trace of \(X(\frP_D^m)^2\) is in \(\pp_L^{m+1}\). The test character cancels the difference of the Fourier phases on the full shell, while the potentially nonlinear scalar factor \(\xi\circ\det\) is common.
Indeed with the shell written \((\alpha-X)(1+Y)\) the
variable phase differs from that on \(\alpha(1+Y)\) by
\(\phi_{m,L}(-\tr(XY))\), exactly the test value on \(1+Y\).
The original volumes agree and the reference functional
equation makes the common dual integral nonzero. The unit-norm calculation at \(1-X/\alpha\) gives \(\lambda_\tau(f(X)^{-1})\) as before. Also \(\lambda_{L/F}^2=1\), so the reference is \(w_m(V)^2=w_m(\Pi)^2\). This proves the displayed ratio arithmetically.

For \(t>m\) use step~\hyperlink{proofstep:2716845}{(12)} of
Proposition~\ref{calcs:C1.2}, which only uses the field label on
\(F^\times U_L^1\). The conductor calculation extends these comparisons
to all \(s\). For the inverse on this family, start from the prescribed principal-unit character and central character, construct its regular simple type, and vary the residual torus character. Twisting the extended type by a character of \(k_4^\times/k^\times\) multiplies each compact field endpoint by its value there. On the arithmetic side the same tame twist multiplies the Tate endpoints by exactly those values. Thus every tame extension of the fixed principal-unit and central data is attained. The local converse theorem gives uniqueness of the representation for each parameter, and the linear and quadratic probes give uniqueness of its tame label for each type. To compare different embeddings, conjugate each regular type so that its field is the fixed unramified multiplication algebra and \(J=L^\times K_j\). Conjugacy of extended maximal simple types then puts the conjugator in the normalizer of \(J\). Its unique fixed lattice class makes this normalizer integral up to the centre. Modulo \(\pp^j\) it normalizes the multiplication algebra spanned by the images of its units. The centralizer on its free rank-one module is its group of multiplication units, and its algebra automorphisms are residue Frobenius powers. The normalizer thus consists of \(J\) and these Frobenius actions. Inner conjugation by \(J\) preserves the scalar principal-unit data and the torus determinant. This identifies precisely the expected Frobenius ambiguity.
\end{proof}

\section{A quadratic leading residue at an integral minimum}\label{app:C2}\runningguide{Part \thepart\quad\S\thesection\qquad A quadratic leading residue at an integral minimum}

Removing the leading character leaves a rank-two datum over the
unramified quadratic field. The support of the integral depends
on whether the two leading orbits coincide. When they do, we
apply the lower-rank functional equation before averaging over the
field units.

\subsection{The residual type over the unramified quadratic field}

\begin{proposition}[Quadratic leading residue and the residual representation]\label{calcs:C2.1}
An irreducible quartic Weil representation \(\Sigma\) of positive integral break \(m\) with quadratic leading residue has the form
\[
 \Sigma=\Ind_{W_K}^{W_F}(\mu S),
\]
where \(K/F\) is unramified quadratic, \(\mu\) has depth \(m\), and \(S\) is irreducible of rank two and break less than \(m\). These data are unique up to conjugation and replacing \((\mu,S)\) by \((\mu\kappa,S\kappa^{-1})\) with \(\operatorname{depth}\kappa<m\). For a matching test \(\eta=\mu^{-1}\zeta\), with \(\operatorname{depth}\zeta<m\), its tensor factor is the product of the two Mackey factors over \(K\), and its Artin conductor is \(4m+8+2\Sw_K(S\zeta)\).
\end{proposition}
\begin{proof}
\proofstep{1}{Weil extraction from the top ramification quotient}\hypertarget{proofstep:2740625}{} We use Lemma~\ref{calc:255xy} to extract the Weil-side data.  For integral \(m>0\) use the classical quotient \(D_m=G_F^m/G_F^{m+}\). The following argument applies in both characteristics, including \(m=1\). For every finite tame \(B/F\) use \(\psi_B=\psi_F\circ\Tr_{B/F}\) of conductor ideal \(\pp_B\). A digit \(b\in k_B\) defines a character of \(D_m\) by extending
\begin{equation*}
\fitmath{.987\linewidth}{1+x\longmapsto\psi_B(\varpi_F^{-m}\widetilde b\,x)
 \qquad (v_Bx\ge e(B/F)m)}
\end{equation*}
to \(B^\times\) and restricting via local reciprocity. This is well-defined and injective by tame Herbrand restriction and the ramification theorem in abelian class field theory. It is compatible with every further tame extension: in the norm at that depth the trace gives the displayed character and all higher terms have ground order \(>e(B/F)m\). It is equivariant under conjugation, using the fixed ground uniformizer and the trace characters.

Every character \(\lambda\ne1\) of \(D_m\) occurs in this way. Choose a finite Galois quotient through which it factors on \(G_F^m\), possible by continuity on that closed subgroup. First divide this quotient by the image of \(G_F^{m+}\),
which is normal and killed by the given character on the image
of \(G_F^m\). Thus the latter image is now the last nonzero
ramification subgroup. Let \(B\) be the fixed field of the image of wild inertia in that quotient. This is a finite tame Galois extension, possibly of residue degree divisible by \(p\). Induce \(\lambda\) from the terminal subgroup to the wild image and take an irreducible constituent containing it. Its degree \(r\) is a power of \(p\) and its break over \(B\) is \(e(B/F)m\). The terminal subgroup is central there by the lower ramification commutator bound, so Schur's lemma gives the required scalar. We apply Lemma~\ref{calcs:A3.1-84043-0} with one additional line over \(B\), choosing its leading coefficient to give the negative of the \(r\)-th root of the initial tame-variation digit. This is possible since \(k_B\) is perfect and the line has integral height. The last action cancels, so the inverse of this line on \(D_m\) equals \(\lambda\).

Thus the digit construction identifies the full continuous character group with \(\bar k\), with its ordinary residue action. In particular each character fixed by the \(d\)-th power of Frobenius is realized already over the unramified degree-\(d\) field. No choice of tame extension or irreducible constituent persists in the digit.

Let \(\Sigma\) be irreducible of rank four with last break \(m\) and top orbit of length two. Put \(K=F_2\) for the unramified quadratic extension, let \(\gamma\) be the nontrivial element of \(\Gal(K/F)\), and choose a character \(\mu\) of \(K^\times\) lifting one member of the orbit. Its depth is \(m\). The corresponding two-dimensional isotypic subspace is irreducible under its stabilizer \(W_K\) by Clifford theory. Twisting that subspace by \(\mu^{-1}\) kills \(G_F^m\), so it gives an irreducible rank-two representation \(S\) of break \(<m\) (possibly tame). Thus \(\Sigma=\Ind_{W_K}^{W_F}(\mu S)\). Conversely, these data give an irreducible induction with the prescribed top orbit, since the two top characters are distinct. Changing the lift to \(\mu\kappa\) replaces \(S\) by \(S\kappa^{-1}\) with \(\operatorname{depth}\kappa<m\). Choosing the other member of the orbit conjugates all the data.

\proofstep{2}{The matching quadratic test}\hypertarget{proofstep:2743929}{}  For a character \(\zeta\) of \(K^\times\) of depth \(<m\), put \(\eta=\mu^{-1}\zeta\) and \(T_\eta=\Ind_{W_K}^{W_F}\eta\). Then \(T_\eta\) is irreducible. The tensor identity and the two cosets of \(W_K\) give the two inductions from \(K\) of \(S\zeta\) and \(S(\mu/\mu^\gamma)\zeta^\gamma\). With \(\psi_K=\psi_F\circ\Tr_{K/F}\) the full arithmetic factor and conductor consequently satisfy
\begin{equation*}
\fitmath{.987\linewidth}{\begin{aligned}
 \eps_F(s,\Sigma\otimes T_\eta,\psi_F)
 &=\eps_K(s,S\zeta,\psi_K)\,
   \eps_K(s,S(\mu/\mu^\gamma)\zeta^\gamma,\psi_K),\\
 a_F(\Sigma\otimes T_\eta)
 &=4m+8+2\Sw_K(S\zeta).
\end{aligned}}
\end{equation*}
The induction constant contributes \(\lambda_{K/F}(\psi_F)^4=1\). The character \(\mu/\mu^\gamma\) has break exactly \(m\) even in residue characteristic two because its top characters differ. This makes the second rank-two summand over \(K\) isoclinic of break \(m\). Each rank-two summand is irreducible and has no inertia invariants. Unramified quadratic induction doubles its Swan conductor. In particular, if \(r=\Sw_K(S)\) is odd and \(h=\Sw_K(\zeta)\), then \(\Sw_K(S\zeta)=\max(r,2h)\) by unequal breaks. This gives the matching conductor at every \(m\), including the values \(12\) and \(14\) for \(m=1\) and residual Swan zero and one. Rank-two LLC expresses each factor on the right as a standard factor of a known \(\GL_2(K)\) representation. The compact integral, including its phase, is evaluated in the following sections for the indicated residual data.
\end{proof}

\begin{lemma}[The conductor of a matching quadratic test]\label{calcs:C2.2}
Let \(\Pi\) be one of the normalized quartic types with residual rank-two representation \(\pi_K=\mu\pi_0\) over the unramified quadratic field \(K\), where \(\operatorname{depth}\pi_0<m\). For \(\eta=\mu^{-1}\zeta\) with \(\operatorname{depth}\zeta<m\),
\[
 a_F(\Pi\times\tau_\eta)=8+4m+2\Sw_K(\pi_0\zeta),
 \qquad L(s,\Pi\times\tau_\eta)=1.
\]
These formulas follow from the matching integrals for the tame residual, period-two, and positive-depth period-one types.
\end{lemma}
\begin{proof}
Indeed the two nonzero determinant coefficients in
\ref{calcs:C2.3}--\ref{calcs:C2.4}, \ref{calcs:C2.7}, and
\ref{calcs:C2.9}--\ref{calcs:C2.13} give this spectral exponent
for the tame residual, period-two, and positive-depth period-one
types, respectively. Those calculations retain the full middle
coefficient, so their quotient also determines the signed constant.
The unequal ranks give trivial Euler factors. This agrees with the
Mackey calculation in \ref{calcs:C2.1}, using the established
rank-two scalar comparison for \(\pi_0\zeta\). When
\(r_0=\Sw_K(\pi_0)\) is odd, the residual Swan is
\(\max(r_0,2\Sw\zeta)\). These conductor statements
are consequences of the integrals below and are not inputs to them.
\end{proof}

\begin{lemma}[Tame residual comparison at odd depth]\label{calcs:C2.3}
Let the outer integral depth \(m\) be odd, let the residual representation \(S\) over the unramified quadratic field \(K\) be irreducible and tame, and let \(\zeta\) be tame, with arbitrary unramified part. For the matching test defined by \(\eta=\mu^{-1}\zeta\), the period-one compact factor equals the product of the two arithmetic factors over \(K\), including its phase, and has Artin conductor \(4m+8\).
\end{lemma}
\begin{proof}
Suppose \(m=2b-1\), \(S\) is an irreducible tame representation of \(W_K\), and \(\zeta\) is tame, allowing arbitrary unramified parts. Take \(\psi_F\) with conductor ideal \(\pp_F\), \(\psi_K=\psi_F\circ\Tr_{K/F}\), and \(a=\varpi^{-m}t\) an ordinary coefficient of \(\mu\) on \(U_K^b\). Write \(D=a-a^\sigma\), \(d=\varpi^mD=t-t^\sigma\), and \(\omega_0=\det S\) as a character of \(K^\times\). For the period-one type with finite cuspidal factor belonging to \(S\), the compact integral has the exact value
\begin{equation*}
\fitmath{.987\linewidth}{\gamma_F(s,\Pi\times\tau_{\mu^{-1}\zeta},\psi_F)
 =q^{4m(1/2-s)}w_K(S\zeta,\psi_K)\,
   \omega_0(D^{-1})\zeta(D^{-1})^2
 =\eps_F(s,\Ind_{K}^{F}(\mu S)
                 \otimes\Ind_{K}^{F}(\mu^{-1}\zeta),\psi_F).}
\end{equation*}
Here \(w=\varepsilon(1/2)\), \(q=|k_F|\), and the induction symbols are for Weil groups. On \(J=K^\times\GL_2(\OO_K)(1+\varpi^bM_4(\OO_F))\) the inducing representation at \(yk\) is \(\mu(\det_K y)\rho_0(y)\psi_F(\tr_F a(k-I))\), with \(\rho_0\) the extended depth-zero type. Determinant linearization on the intersection uses \(2b=m+1\). For the quadratic test the torus character is \(\lambda(c)=(-1)^{v_K(c)}\mu^{-1}(c)\zeta(c)\), with opposite ordinary character on \(K_b^{(2)}=1+\varpi^b M_2(\OO_F)\). We use the quartic physical basis \((e,ae,\varpi^{-m}f,\varpi^{-m}af)\) and quadratic basis \((1,a)\). In integral coordinates \((e,te,f,tf)\) the quartic generic character is \(\psi_F(\varpi^{-m}n_{12}+n_{23}+\varpi^{-m}n_{34})\). On the upper \(K\)-linear block \(z\), the middle entry reduces to the coefficient of \(\bar t\) in \(\bar z\), namely \(\Tr_{k_2/k}(\bar z/\bar d)\). Take the normalized finite cuspidal Bessel coefficient for this character on \(\rho_0\). The two outer entries supply the ordinary character. These restrictions construct the Whittaker functions on the unipotent translates of the two inducing groups.

In the two local Rankin--Selberg integrals \(j=1,0\), write \(Y=M_c k\), \(k\in K_b^{(2)}\), for the quadratic variable modulo its upper unipotent subgroup; \(M_c\) denotes multiplication in \((1,t)\). The source arguments in integral coordinates are respectively
\begin{equation*}
\fitmath{.987\linewidth}{\begin{pmatrix}Y&0\\Z&I\end{pmatrix},\quad
Z=\begin{pmatrix}\varpi^{-m}x_1&x_2\\0&0\end{pmatrix},
\qquad
\begin{pmatrix}0&\varpi^m I\\\varpi^{-m}Y&0\end{pmatrix}.}
\end{equation*}
In the first integral left upper multiplication fixes the last row. Its valuation forces the central valuation to be zero, and the determinant then gives \(v_K(c)=0\). The lower-left block after upper elimination still equals \(Z\), since its second row is zero. Reduction modulo \(\varpi^b\) must be a multiplication block. The second row of such a block determines it over \(\OO_F/\varpi^b\), so \(x_1\in\pp^{m+b}\) and \(x_2\in\pp^b\). Conversely the matrix belongs to \(J\) for these \(x_i\). The finite term \(\mathcal B(\diag(\bar c,1))\) vanishes unless \(\bar c=1\), by left and right Whittaker covariance, and equals one there. The two ordinary characters cancel. The volume in \(x\) is \(q^{-2m}\) with self-dual measure. Let \(M\) be the volume of a quadratic quotient cell \(N_2K_b^{(2)}\). The first integral is \(M[U_K^1:U_K^b]q^{-2m}\), up to the common coordinate change.

In the dual integral the last row has valuation \(v_K(c)-m\) and the determinant has valuation \(2v_K(c)\). The corresponding scalar valuation is both \(v_K(c)-m\) and \(v_K(c)/2\), giving \(c=\varpi^{2m}u\). After central division by \(\varpi^m\) the matrix is \(P_0(M_u)\diag(k,I)\), \(P_0(y)=\bigl(\begin{smallmatrix}0&I\\y&0\end{smallmatrix}\bigr)\). Units are disjoint modulo \(U_K^b\) on the quotient, since a multiplication matrix which is upper unipotent modulo \(\varpi^b\) is the identity there. Each cell has measure \(M\) by right translation. Each nonzero residue occurs \([U_K^1:U_K^b]\) times. The determinant contributes \(q^{-4ms}\). The central type values give \(\omega_0(\varpi)^m\zeta(\varpi)^{2m}\); the factors at \(-1\), including the Rankin--Selberg sign, have product \(\zeta(-1)=1\).

Write \(Q=q^2\), \(S=\Ind_{L}^{K}\theta\), and use bars
for the residue characters. The finite Whittaker projector
averages the cuspidal character at \(n(x)P_0(u)\) against
\(Q^{-1}\bar\psi_K(-x/\bar d)\), where \(x\in k_2\).
The trace and determinant are \(xu,-u\). Split regular
classes give zero, a nonscalar Jordan class gives one
negative character value, and an elliptic class gives two
negative conjugate values. There is no scalar class since
\(u\ne0\). Thus each eigenvalue \(v\in k_4^\times\) occurs
once, with \(u=Nv\) and \(x=\Tr(v^{-1})\) in characteristic
two. Hence
\[
 \begin{aligned}
 \sum_{u\in k_2^\times}\bar\zeta(u)\mathcal B(P_0(u))
 &=-Q^{-1}\sum_{v\in k_4^\times}
   \bar\theta(v)\bar\zeta(Nv)\,
   \bar\psi_K(\Tr(v^{-1})/\bar d)\\
 &=\omega_0(d)^{-1}\zeta(d)^{-2}w_K(S\zeta).
 \end{aligned}
\]
For the last equality substitute \(1/(\bar d v)\) in the
sum. The sign is \(\lambda_{L/K}=-1\) for conductor ideal
\(\pp_K\).
On the Weil side put \(\delta=\mu/\mu^\sigma\). Conjugation and the Tate functional equation give \(w_K(\delta)^2=\delta(-1)=1\). Tame twisting at its ordinary coefficient \(D\) gives \(w_K(S\delta\zeta^\sigma)=\omega_0(D^{-1})\zeta(D^{-1})^2\), using \(D^\sigma=-D\). The product has the displayed phase and pair conductor \(4m+8\). The proof works for every \(v_F(2)\ge1\). See \cite{JPSS} for the local functional equation and \cite{BHGL2} for finite cuspidal characters and the unramified quadratic case.
\end{proof}

\begin{lemma}[Tame residual comparison at even depth]\label{calcs:C2.4}
The tame residual comparison of Lemma~\ref{calcs:C2.3} also holds at every even outer depth \(m\ge2\), with the normalized multiplicity-two extension. It preserves the full signed local constant over every finite extension of \(\mathbf Q_2\), without a restriction on \(v_F(2)\).
\end{lemma}
\begin{proof}
Let \(m=2j\ge2\), with the same \(a,t,D,d,S,\zeta\) as in the preceding tame comparison. Give the quartic extension the following normalization. On \(K^\times(1+\varpi^jM_2(\OO_F))\) let \(\kappa_1\) be the unramified-quadratic type for \(\Ind_{K}^{F}\mu\). In the multiplicity-two quartic extension \(\kappa_2\), take the subspace fixed by the upper off-diagonal semilinear group in the middle grade. On this subspace prescribe \(\kappa_1\otimes\kappa_1\) on
the two diagonal copies of
\(\OO_K^\times(1+\varpi^jM_2(\OO_F))\), and
\(\kappa_2(\varpi)=\kappa_1(\varpi)^2\).
Only a common uniformizer power is present, since a diagonal
element of the quartic inducing group preserves the integral
lattice up to homothety. The finite cuspidal part of the full quartic type is still \(\rho_0\). The test is the contragredient \(\kappa_1^\vee\) times the tame torus character \(\zeta\). In this normalization the displayed odd-depth factor, with \(4m+8\) for the conductor, holds also at every even \(m\). For the quadratic normalization, see \cite[\S\S3.6--3.8]{GerardinKutzko80}.

Here is the sign and normalization at the middle grade. Write \(L=k_2\), \(\Psi_L=\bar\psi_F\circ\Tr_{L/k}\). For a semilinear digit \(B\in M_2(L)\), use \(1+\varpi^j\widetilde B\sigma\). Multiplication gives the cocycle \(\Psi_L(\bar t\,\tr(BC^\sigma))\). Errors in the additive lift are semilinear of depth \(j+1\) and have trace zero; terms of depth \(3j\) are ordinary with trivial character. In particular the term \(2\varpi^j\widetilde B\sigma\) in a square has trace zero even when \(v_F(2)=1\). The two diagonal directions give identical one-plane representations. For the upper and lower off-diagonal directions a Schrödinger model on functions on \(L\) uses multiplication by \(b(x,u)=\Psi_L(\bar d x u^q)\) and translation by \(y\). The signed Weyl element \(w=\bigl(\begin{smallmatrix}0&1\\-1&0\end{smallmatrix}\bigr)\) acts as a scalar times interchange of the two diagonal factors and the Fourier transform with kernel \(q^{-1}b(x,u)\).

To determine the scalar put \(J_0=w\). The subspace on which \(BJ_0\) is Hermitian consists of \(B=\bigl(\begin{smallmatrix}z&x\\y&z^q\end{smallmatrix}\bigr)\) with \(z\in L\), \(x,y\in k\). It is Lagrangian. The polarization of \(\bar\psi_F(\bar d(Nz+xy))\) is exactly the cocycle on that subspace. The corresponding one-dimensional eigenspace is invariant under \(\SL_2(\OO_K)\): conjugation on \(BJ_0\) is \(Z\mapsto gZ(g^\sigma)^t\) and preserves its determinant. This group acts trivially on the line, since it is generated by elementary unipotents and each is a commutator with \(\diag(v,v^{-1})\) for a unit with \(v^2-1\) invertible. Such a unit exists because \(|L|\ge4\). The off-diagonal factor of the line is spanned by \(1_k\), fixed by the normalized Fourier transform since \(k\) is its own annihilator. The diagonal graph line is fixed by the interchange with sign \(+1\): it has nonzero projection on \(u\otimes u\) for a common one-plane vector of the \(k\)-direction. On the intersection \((z,z)\), \(z\in k\), the character values agree by the exact square law \(\bar\psi_F(\bar d z^2)\); expanding the two Lagrangian character projectors gives squared overlap \(1/q\). Thus the genuine action of \(w\) has Fourier scalar \(+1\), and its compression to the upper-invariant space is \(q^{-1}\) times interchange.

On the upper-fixed space the two diagonal Heisenberg groups
act irreducibly together, by the two plane factors. The simple
character on \(1+\varpi M_2(\OO_K)\) is \(\mu\circ\det_K\),
agreeing on each diagonal principal unit with \(\kappa_1\).
Thus Schur's lemma leaves just two residue characters on the
diagonal unit tori for any initial extension. The nonzero compressed interchange makes the characters equal. A single inverse determinant twist gives precisely the specified normalization. Integral upper \(K\)-unipotents act trivially here: they commute with both diagonal plane actions on this space after removing upper semilinear increments. The resulting scalar character of the upper root group is trivial by conjugating with a diagonal unit whose reduction is different from one. The central value fixes the remaining unramified choice. Replacing \(\mu\) by a tame twist multiplies the normalized extension by the matching determinant twist, which is absorbed inversely in the residual type.

We use the same two integral matrices as at odd depth, now with \(k\in1+\varpi^jM_2(\OO_F)\) and right vector the finite Whittaker vector times \(u\otimes u\) times \(\delta_0\) on the off-diagonal factor. The last-row and determinant tests still give \(v_K(c)=0,2m\) in the two integrals. On ordinary support the multiplication-block condition forces \(Z\in\varpi^jM_2\). Projection on the upper-invariant line then kills the lower off-diagonal semilinear digit. Its residue would therefore have to be \(K\)-linear, and its zero second row forces that digit to vanish. Thus \(Z\in\varpi^{j+1}M_2\); the source ordinary trace on this row is trivial. The self-dual row volume is \(q^{-2m-1}\). The dual Weyl compression contributes \(q^{-1}\) and the signed-to-unsigned conversion cancels the Rankin--Selberg central sign. For a fixed unit translate \(M_c\), push Haar probability on
\(K_j^{(2)}\) to the quotient cell, using that \(M_c\)
normalizes this group. After the interchange and removal of
the characters, the common integrand on the two cells is
\(\lvert\langle u,\kappa_1(M_c k)u\rangle\rvert^2\).
Its average is \(1/q\) by irreducibility on \(K_j^{(2)}\)
and Schur orthogonality. Hence the net measure ratio is again \(q^{2m}\) at the central point before the determinant weight. The remaining finite Bessel sum, central values, and arithmetic two-factor calculation are exactly those displayed at odd depth. In particular the equality includes the phase for all finite \(F/\mathbf Q_2\), without a bound on \(v_F(2)\).
\end{proof}

\begin{proposition}[The residual type of a period-two quartic type]\label{calcs:C2.5}
Let \((J,\Lambda)\) be an extended maximal simple quartic type on a period-two chain, of positive integral normalized depth \(m\) and nonscalar quadratic leading residue. Its defining field has ramification index two and residue degree two. Over its maximal unramified quadratic subfield \(K\), the type determines a rank-two type \(\pi_K=\mu\pi_0\), where \(\mu\) has depth \(m\) and \(\pi_0\) has odd Swan conductor \(r_0<2m\). The remaining ambiguity is an unramified sign; the determinant and standard factors are independent of this ambiguity.
\end{proposition}
\begin{proof}
Let \((J,\Lambda)\) be a given extended maximal simple type on a period-two chain, with simple coefficient \(H\) of integral normalized depth \(m>0\) and nonscalar quadratic leading residue. Put \(D=F[H]\). Maximality makes the chain period one over \(D\), so \(e(D/F)=2\). The residue field contains \(k_2\) and the degree divides four, hence \(D/F\) has degree four and residue degree two. Let \(K\) be its maximal unramified subfield, \(B=\End_K(D)\), \(P\) the radical of the chain order and \(P_B^i=P^i\cap B\). Choose \(C\in K\) maximizing \(v_D(H-C)\). An even value can be improved since \(D\) and \(K\) have the same residue field. An integral value is impossible: the projection onto one of the two successive \(k_2\)-lines then commutes with \(H\) modulo the order, although its unequal diagonal residues put it outside \(\OO_D+P\). This contradicts the negative critical exponent of the simple stratum. Thus \(\beta_0=H-C\) has valuation \(-r_0\) with \(r_0=2d-1\), \(1\le d\le m\).

The residue of \(\varpi^m C\) generates \(k_2/k\), so \(C\) is minimal of chain level \(2m\). Unramified étaleness splits each \(P^i\) into linear and \(\sigma\)-semilinear parts over \(K\), without division by two. On the latter, commutation with \(H\) shifts grades by exactly \(-2m\), since the leading residue differs from its conjugate. On \(B\) it is commutation with \(\beta_0\), whose odd leading term interchanges the two graded lines up to translation. Thus for an integral linear map the grade improves on \(-r_0\) exactly when the diagonal residues agree, that is, the map belongs to \(\OO_D+P_B^1\). Unequal residues attain \(-r_0\). Hence \(k_0(H)=-r_0\) and \(C\) is a simple approximation at that cut.

Both recursive indices are \(d\le m\). Intersecting the minimal groups for \(C\) with \(1+P^d\) gives \((1+P_B^d)(1+P^{m+1})\) and \((1+P_B^d)(1+P^m)\), respectively. Thus \(J=J_B(1+P^m)\), \(J^1=J_B^1(1+P^m)\), \(H^1=J_B^1(1+P^{m+1})\), where \(J_B=D^\times(1+P_B^d)\) and \(J_B^1=U_D^1(1+P_B^d)\). The full approximant character on \(1+P_B^1\) factors through \(\det_K\) by a character \(\mu\). Testing on \(\diag(1+x,1)\) for \(v_K(x)\ge\lceil(m+1)/2\rceil\) shows that \(\mu\) has depth \(m\) and ordinary coefficient \(C\). The recursion on \(1+P_B^d\) retains \(\mu\circ\det_K\) times the odd ordinary character of \(\beta_0\). On \(1+P^{m+1}\) it gives coefficient \(H\). Indeed for \(Y\in P_B^{m+1}\) the trace has valuation at least \(\lceil(m+1)/2\rceil\) and the determinant has valuation at least \(m+1\). See \cite[Chapter~3]{BK} and \cite[\S7]{BHLift}.

The grade-\(m\) semilinear quotient \(J^1/H^1\) consists of two \(k_2\)-lines. The Heisenberg representation therefore has dimension \(q^2\). A Teichm\"uller unit \(u\) with \(\bar u\notin k\) fixes only zero on this quotient, since it multiplies the semilinear directions by \(\bar u/\bar u^\sigma\). The Heisenberg operators give a basis of its endomorphisms indexed by the quotient, so \(|\tr\Lambda(u)|^2=1\). Remove an extension of the central residue character. For the cyclic group \(k_2^\times/k^\times\), character orthogonality gives \(\sum m_\nu=q^2\) and \(\sum(m_\nu-q+1)^2=1\). Exactly one residue character \(\nu_*\) has multiplicity \(q\), all the others have multiplicity \(q-1\). Restoring the extension gives \(\tr\Lambda(u)=\nu_*(u)\). The principal \(D\)-units act scalarly. A uniformizer of \(D\) preserves this weight space and its square belongs to \(\varpi[k_2^\times]U_D^1\). A field eigenline therefore supplies a character \(\lambda_K\) of \(J_B\); any ambiguity is an unramified sign on the odd degrees. Removing \(\mu\circ\det_K\) yields a genuine rank-two type of odd Swan \(r_0\). Write \(\pi_K=\mu\pi_0\) for the compact induction before removing this twist. The determinant and the standard factors below are independent of that remaining sign.
\end{proof}

\subsection{Scalar factors and the period-two normalization}

\begin{proposition}[Scalar factors of the period-two type]\label{calcs:C2.6}
For a normalized period-two quartic type \(\Pi\) and its associated rank-two type \(\pi_K\) over the unramified quadratic field \(K\), every character \(\chi:F^\times\to\mathbf C^\times\) satisfies
\[
 \eps_F(s,\Pi\otimes\chi,\psi_F)
 =\varepsilon_K\bigl(s,\pi_K\otimes(\chi\circ N_{K/F}),\psi_K\bigr).
\]
The equality retains the full determinant and signed middle coefficient.
\end{proposition}
\begin{proof}

For \(\Sw\chi\le m\), absorb an ordinary coefficient of \(\chi\) into \(C\), and transfer the determinant character to \(B^\times\) by the norm. The leading residue \(s_0=\overline{\varpi^mH}\) changes by an element of \(k\), so still belongs to \(k_2\setminus k\). Denote the translated coefficient again by \(H\). In the two Godement--Jacquet integrals take the opposite ordinary character on \(1+P^{m+1}\) and \(1+P_B^{m+1}\). Their ordinary integrals are positive volumes. Trace duality gives the Fourier supports \(H(1+P^m)\) and \(H(1+P_B^m)\), with additive factor \(\psi_F(\tr_F y)\) on the former and its restriction on the latter. We use the normalized trace coefficient of the inducing representation, extended by zero, and the corresponding character coefficient on \(B^\times\).

Write \(y=g(1+v)\), \(g=H(1+w_B)\) with \(w_B\in P_B^m\) and \(v\) semilinear in \(P^m\). On this semilinear lattice \(\Ad_{g^{-1}}-1\) is invertible by reduction on each grade, where it acts by \(s_0^\sigma/s_0-1\). Solve \((\Ad_{g^{-1}}-1)z=v\). Then \((1+z)g(1+z)^{-1}=g(1+v(1+z)^{-1})\). The difference from \(y\) is ordinary at grade \(2m\). Up to sign its only possible trace in the ordinary character is \(\tr_F(Hvz)\); terms at grade \(3m\) vanish in the character. On the leading grade this trace is a \(k\)-multiple of \(\overline{\varpi^{-m}\tr_F(v^2)}\), since the coefficient reduces to \(N(s_0)/(s_0+s_0^\sigma)\). Here the mixed-characteristic calculation is essential. A semilinear map has \(F\)-trace zero, so \(\tr_F(v^2)=-2e_2(v)\), where \(e_2\) is its second characteristic coefficient. Each principal minor contributing to \(e_2(v)\) has valuation at least \(m\): for odd \(m\) the opposite off-diagonal blocks have depths \((m-1)/2,(m+1)/2\), and for even \(m\) all entries have depth at least \(m/2\). Consequently \(\varpi^{-m}\tr_F(v^2)\in\pp_F\), including \(v_F(2)=1\).

It follows that the type trace at \(y^{-1}\) equals that at \(g^{-1}\). The additive trace also agrees because the \(K\)-semilinear term has zero trace. The factor \(1+w_B\) acts scalarly. The nonrational residue of \(\varpi^mH\) has trace \(\nu_*\), and its remaining field factors lie in \(F^\times U_D^1\). The trace at \(g^{-1}\) is therefore exactly \(\lambda_K(g^{-1})\) before division by the dimension of the quartic inducing representation. Integrating out the semilinear directions gives a positive constant. At the central point unitarity of both local constants fixes this constant to one in their quotient. The Swan conductors are \(4m\) and \(2m\), and \(q_K=q^2\); the spectral exponents agree. Unramified twisting gives the assertion for nonunitary data.

For \(h=\Sw\chi>m\) choose an ordinary coefficient \(c\in F\), \(v_F(c)=-h\), and put \(G=H+cI\). The same \(c\) is an ordinary coefficient for \(\chi_K=\chi\circ N_{K/F}\) by trace and norm linearization. Compare the quartic Godement--Jacquet integral with that of the principal series of four copies of \(\chi\). On \(1+P^{h+1}\) use the opposite ordinary characters of \(G\) and \(cI\), respectively. For \(x\in P^{h+1}\), \(\tr(x)\) has valuation at least \(\lceil(h+1)/2\rceil\), and every characteristic coefficient of degree at least two is in \(\pp^{h+1}\). Both ordinary integrals are the same volume. The Fourier supports are \(G(1+P^h)\) and \(c(1+P^h)\). At \(1+w\in1+P^h\) the original type is already ordinary, since \(h\ge m+1\). After cancellation of \(\psi_F(\tr Hw)\), the remaining integrand on both supports is \(\psi_F(c\tr w)\chi(\det_F(1+w))^{-1}\), times the respective constant field and phase factors. The spherical coefficient of the untwisted principal series is one there. Its functional equation makes the common integral nonzero.
\begin{equation*}
\fitmath{.987\linewidth}{\frac{\eps_F(s,\Pi\chi,\psi_F)}
            {\eps_F(s,\chi,\psi_F)^4}
  =\lambda_K(G^{-1})\,
    \chi\!\left(\frac{c^4}{\det_F G}\right)
    \psi_F(\tr_F H)
  =\frac{\eps_K(s,\pi_K\chi_K,\psi_K)}
            {\eps_K(s,\chi_K,\psi_K)^2}.}
\end{equation*}
Indeed \(G=c(1+H/c)\in F^\times U_D^1\), so its quartic type value is the scalar \(\lambda_K(G)\). The identical calculation in \(B\), with a two-character principal series, gives the last quotient by \(\det_F G=N_{K/F}\det_KG\) and compatibility of trace. Finally, unramified quadratic induction of \(\chi_K\) is \(\chi\oplus\chi\delta_{K/F}\). The unramified twist and induction constants are signs, hence \(\eps_K(s,\chi_K,\psi_K)^2=\eps_F(s,\chi,\psi_F)^4\). This proves the scalar comparison for all \(h>m\), including depths immediately above \(m\). Together with rank-two scalar compatibility it identifies the standard factors with those of \(\Ind_{W_K}^{W_F}(\mu S)\) whenever \(S\) corresponds to \(\pi_0\). The calculation for \(h\le m\) adapts the period-two centralizer argument in the characteristic-two part above. The comparison with the principal series treats the complementary range directly over \(F\).

\proofstep{1}{Scalar comparison and the defining type}\hypertarget{proofstep:2768750}{}  The critical exponent and the restrictions of the character were computed in Proposition~\ref{calcs:C2.5}. Conversely, given the marked rank-two field and character one takes \(H=C+\beta_0\). Its field contains \(K\) by lifting the nonscalar leading residue and hence contains \(\beta_0\); the critical exponent check applies unchanged. On the two semilinear lines nondegeneracy follows from multiplication by \(\bar s_0-\bar s_0^\sigma\) and trace duality. The cyclic residue action has the distinguished character described above since \(\sum_\nu m_\nu^2=(q^4+q)/(q+1)\); subtracting \(q-1\) from every multiplicity leaves square sum one and sum one.

In the first scalar integral the quotient of the two middle-set sizes is \(q^4\), the order of the semilinear quotient. Self-dual normalization contributes its inverse square root \(q^{-2}\) on the quartic side relative to the quadratic one. The normalized trace at the nonrational unit contributes another \(q^{-2}\), so the product is one. The trace cancellation for the conjugation uses \(N(s_0)/(s_0-s_0^\sigma)\) on the residue, which lies in \(k\) in residue characteristic two. Equivalently, the trace of \(v^2\) on that grade is already zero: for even \(m\) each semilinear diagonal square is a residue norm with trace zero, and for odd \(m\) the two block products have the same ground trace. This proves the calculation uniformly in both characteristics. In the greater-height scalar comparison the endpoint \(G/c\) is principal and \(1+P^h\) is ordinary for the old type. Comparing with the unramified principal series retains the full determinant at the middle digit, so no square root is extracted from a quadratic test.
\end{proof}

\begin{proposition}[Matching tests and the intrinsic period-two normalization]\label{calcs:C2.7}
Let \(\pi_K=\mu\pi_0\), with \(r_0=\Sw_K(\pi_0)=2d-1<2m\). There is a unique choice of the remaining period-two sign, up to conjugation of \(K/F\), for which every matching test \(\eta=\mu^{-1}\zeta\), with \(h=\Sw_K\zeta<m\), satisfies
\[
 \eps_F(s,\Pi\times\tau_\eta,\psi_F)
 =\eps_K(s,\pi_0\zeta,\psi_K)
  \eps_K(s,\pi_0(\mu/\mu^\sigma)\zeta^\sigma,\psi_K).
\]
Its Swan conductor is \(2(r_0+2m)\) for \(h<d\), and \(4(m+h)\) for \(d\le h<m\).
\end{proposition}
\begin{proof}
We take \(h=0\) for tame or unramified \(\zeta\).
The tensor Artin conductor exceeds the stated Swan conductor by eight. Via the scalar correspondence for \(\GL_2(K)\), these are the two Weil factors above. We give the lattice and middle-operator computations over the given field. The companion identity retains the signed trace before reduction to the residue field.

Write \(X=\varpi^d\beta_0\), a uniformizer of \(D\), \(s_0=\varpi^mC\), \(M=\varpi^mH=s_0+\varpi^{m-d}X\). Choose an ordinary coefficient \(C_\zeta\), zero for tame \(\zeta\), and put \(A=s_0-\varpi^m C_\zeta\). The test has ordinary coefficient \(-A/\varpi^m\). Write \(t=\max(d,h)\), \(z=\varpi^{m-t}\), \(p=A+A^\sigma\), \(g(W)=(W-A)(W-A^\sigma)\) and \(\Phi=\operatorname{char}_F(M)\). Define
\begin{equation*}
\fitmath{.987\linewidth}{\begin{gathered}
Y=g(M)/z,\qquad B=\Phi(A)/z^2,\qquad
\Phi=g^2+(a_0+a_1W)g+b_0+b_1W,\qquad
a_1=2p-\Tr_{D/F}M.\\
\gamma_1=(M-A)/\varpi^m,\quad \gamma_2=(M-A^\sigma)/\varpi^m,\quad
\psi_K(\Tr_{D/K}\gamma_1)
\psi_K(\Tr_{D/K}\gamma_2)
=\psi_F(-2a_1/\varpi^m).
\end{gathered}}
\end{equation*}
In \((1,M,Y,MY)\) let \(G=M_A=\bigl(\begin{smallmatrix}0&-N(A)\\1&p\end{smallmatrix}\bigr)\), with field multiplication matrices in \((1,A)\). Multiplication by \(M\) has blocks \(G,-zM_Be_1\mathbf r_2,z e_1\mathbf r_2,G-(a_0e_1+a_1e_2)\mathbf r_2\), in row order, with \(\mathbf r_2=(0,1)\). Polynomial division gives
\begin{equation*}
\fitmath{.987\linewidth}{M_Y=\begin{pmatrix}0&-M_B V\\I&J/z\end{pmatrix},\qquad
V=I-a_1E_{12},\qquad
J=\begin{pmatrix}-a_0&a_1N(A)-b_1+a_1a_0\\-a_1&-a_0-a_1p+a_1^2\end{pmatrix}.}
\end{equation*}
Consequently \(P_0(g')M_Y=\diag(I,-g'M_B)U\), \(U=\bigl(\begin{smallmatrix}I&J/z\\0&V\end{smallmatrix}\bigr)\). Conjugation by \(U\) makes the lower diagonal block of the source coefficient exactly \(G\), because \(M_Y\) commutes with \(M\) and \(M_B\) with \(G\). The upper-block root has weight \(z\); its value and the root in \(V\) contribute \(-a_1\) apiece. The compact Whittaker character of \(U\) is therefore \(\psi_F(-2a_1/\varpi^m)\). The test occurs on the right translate by \(-M_B^{-1}\); its central value at \(-1\) times the Rankin--Selberg factor \(\omega_\tau(-1)^3\) is one. Both signs are thus evaluated in \(F\).

Here are the measure and determinant changes for this chart.
As in the proof of Proposition~\ref{calcs:C1.2}, put
\(\phi_m(x)=\psi_F(\varpi^{-m}x)\), \(r_2=(0,1)\), and write
\(W_z\) for the source with middle simple-root coefficient
\(z=\varpi^{m-t}\) at \(\phi_m\). The ordinary Whittaker function
for that additive character is \(W_z(D_z\,\cdot\,D_z^{-1})\)
with \(D_z=\diag(I_2,zI_2)\). The direct \(j=0\) argument is
unchanged. The \(j=1\) argument satisfies
\[
 D_z P_0(y)n_+(c r_2)D_z^{-1}
 =z^{-1}P_0(z^2y)n_+(z^{-1}c r_2).
\]
In the dual integral the change to \(y'=z^2y,\ c'=z^{-1}c\)
preserves \(d\dot y\), gives \(dc=|z|^2dc'\), and changes
\(|\det y|^s\) by \(|z|^{-4s}\). The two central factors are
\(\omega_\Pi(z)^{-1}\omega_{\tau_\eta}(z)^{-2}\).
Returning from \(\phi_m\) to \(\psi_F\), a unit direct cell
and a dual cell \(y'=-kM_B^{-1}\) with \(\det k\) a unit
therefore contribute the common multiplier
\[
 \omega_\Pi(\varpi)^{m+t}\omega_{\tau_\eta}(\varpi)^{2(m+t)}
 q^{b_B}\,q^{(8m-4(m-t)-2b_B)(1/2-s)},\qquad b_B=v_K(B),
\]
before the column volume and the two compact coefficients.
Here \(|\det M_B|^{-s}=q^{2b_Bs}\). This calculation also
applies to the period-one matching chart below.

For the direct support write \(y=M_u k_1\) modulo \(N_2\)
on the quadratic test, with \(k_1\in K_i^{(2)}\),
\(i=\lceil m/2\rceil\), and \(M_u\) in the basis \(1,A\).
In the dual chart use the same parametrization for
\(k=-y'M_B\), since \(M_B\) belongs to the test field and
normalizes \(K_i^{(2)}\). The change \(y'\mapsto -y'M_B\)
is a right translation on the quotient. For unit \(u\) the
cells are disjoint modulo \(U_K^i\), because a multiplier
upper unipotent modulo \(\pp^i\) is the identity there by
its first column. They all have the quotient volume of
\(N_2K_i^{(2)}\). On each one integrate over the full
\(K_i^{(2)}\) with probability measure times this volume.
This follows by moving the multiplier to the right using
conjugation on \(K_i^{(2)}\). It applies to the product
of the two coefficients, whose left characters cancel.

For \(h<d\), \(Y\) and \(B\) have valuation one in their respective fields. The residue of \(Y/X\) is \(\overline{s_0-s_0^\sigma}\in k^\times\) and \(\overline{B/\varpi}=\overline{Y^2/\varpi}\). No condition on \(\Tr_{D/K}X\) is needed. To check the shear estimates write \(u=W-A,\ v=W-A^\sigma\); then \(\Phi=(u^2+lu+n')(v^2+l^\sigma v+(n')^\sigma)\), with \(l=-2(s_0-A)-z\Tr_{D/K}X\), \(n'=N_{D/K}(s_0-A+zX)\). Here \(l\in\varpi^{m-d+1}\OO_K\) and \(n'\in\varpi^{2(m-d)+1}\OO_K\). Division shows \(a_i\in\pp^{m-d+1}\), \(b_1\in\pp^{2(m-d)+1}\); \(J/z\) is congruent to \(-M_{(a_0+a_1A)/z}\) modulo \(\pp^{m-d+1}\) and \(V-I\) is in that ideal. This exhibits the shear as \(K\)-linear to the required precision.

Put \(j=\lceil d/2\rceil\). The fixed last covector in the direct integral and the fixed first vector after the dual translation absorb the field factor into \(1+P_B^d\). Indeed a field unit displacing either fixed vector only in grade \(d\) belongs to \(U_D^d\), by the \(D\)-ideal chain or its dual. The two admissible unit groups are \(U_K^j\) times the quadratic middle group, with the stated right translate in the dual. For \(u\in U_K^j\), comparison with the \(K\)-linear diagonal lift of determinant \(u\) introduces an error of grade \(2j+2(m-d)+1\ge m+1\). Its product with the diagonal increment has grade \(4j+2(m-d)+1>2m\). Consequently the full source scalar is \(\mu(u)\psi_K(-C_\zeta(u-1))=\mu(u)\zeta(u)^{-1}\) on each diagonal. The test value cancels it for every such unit even when it has order greater than two. For clarity, in this range the weights of \(1,M,Y,MY\) on
the chain are \(0,0,1,1\). For \(L=e_1l\) in the lower-left
block the ordinary law has trivial phase since the upper-right
coefficient is \(-zM_Be_1\mathbf r_2\). The block has grade
at least \(m+1\) for \(l\in\pp^{\lceil m/2\rceil}\OO_F^2\).
Conjugating as in Proposition~\ref{calcs:C1.2} gives
\(\phi_m(-lc)\) on the left. Consequently the column is
in \(\pp^{\lfloor m/2\rfloor+1}\OO_F^2\), where the upper
block has grade at least \(m+1\) for even \(m\) and at
least \(m\) for odd \(m\). Its simple-root entry is zero.
In the odd case use the prescribed upper line on this
last grade. The column acts trivially in either case.
Its volume is \(q^{m+1-2(\lfloor m/2\rfloor+1)}\).

After removing the column and multiplying by \(M_Y\) on
the right, the dual argument is \(\diag(I,k)U\) and fixes
the first vector. On absorbing the field factor as above,
the diagonal blocks of the compact element are the identity
modulo \(\pp^j\). In the direct integral the first block
therefore gives \(n_1^{-1}M_u k_1\equiv I\pmod{\pp^j}\)
for some upper unipotent \(n_1\). In the dual the last block
gives \(n_2^{-1}M_u k_1 V\equiv I\pmod{\pp^j}\).
Since \(V\) is integral upper unipotent and \(i\ge j\),
both impose \(u\in U_K^j\) by the multiplication row.
The torus actions and the middle operators below evaluate
all these cells, including any zero coefficients.

If \(m=2b-1\), the ordinary character of \(1+\varpi^b M_4(\OO_F)\) in the integral adapted basis has a rank-one projector \(P_L\) in the type. Its middle image is one semilinear Lagrangian; conjugation by \(X\) exchanges it with the transverse one. Expanding the two character projectors in Heisenberg operators gives \(|\tr(P_L\Lambda(X)^{-1})|=q^{-1}\). All field units preserve the line, and a nonrational residue permutes the other ordinary weights without any fixed one, giving the distinguished residue label on the line. On its full distinguished weight space \(\Lambda(X)^2\) is scalar. After multiplying by a square root it is therefore a unitary involution there. It follows that \((-q\tr(P_L\Lambda(X)^{-1}))^2=\lambda_K(X^2)^{-1}\). We use the extension on odd degrees given by
\begin{equation*}
\fitmath{.987\linewidth}{\lambda_K(X)^{-1}=-q\tr(P_L\Lambda(X)^{-1})\qquad (m\ {\rm odd}).}
\end{equation*}
The sign is available for the rank-two type, which only prescribes \(X^2\) on even degrees. In fact both eigenvalues occur on the distinguished weight space. For any residue class \(v\in k_2^\times/k^\times\), \(\Ad(Xv)\) swaps the two middle lines. Its square has only the identity fixed unless \(\overline{X^2/\varpi}\,v^2\) is rational. There is one exceptional class since \(q+1\) is odd; its fixed subspace has at most \(q^2\) elements. The endomorphism trace bound makes the absolute value of the normalized involution trace on the distinguished weight space at most \(2q/(q+1)<2\). It is an even integer since the space has dimension \(q\), hence zero. On the quotient the two ordinary compact-cell volumes coincide, and the cut column has self-dual volume one for \(\psi_F(\varpi^{-m}\,\cdot)\). The determinant of \(M_B\) supplies \(q\) at the central point and the quadratic torus type supplies the unramified minus sign at \(B\). Together they give the stated \(\lambda_K(Y)^{-1}\eta(B)^{-1}\).

If \(m=2l\), \(h<d\), the two middle planes are copies of the contragredient of the true quadratic test on its middle group. The first rank-two diagonal translation is \(\diag(k,I)\); the second is \(U^{-1}\diag(I,k)U\). Conjugating by \(M_Y\) exchanges the planes, acting on one by \(M_B\). The reverse exchange has an ordinary error of grade at least \(m+1\), of trace zero by the exact lower coefficient identity. Thus \(\Lambda(Y)=a_Y(\rho(B)\otimes I)\operatorname{Swap}\), where \(\rho\) denotes the contragredient quadratic type on its field and middle group. The direct Schur average is \(1/q\), the cut column has self-dual volume \(1/q\), and the relative dual contraction contributes \(a_Y^{-1}\) after the determinant factor. On a nonrational Teichm\"uller unit \(v\) the true one-plane trace is \(-\eta(v)^{-1}\); on the uniformizer the extra sign is \(-1\). If \(\overline{B/\varpi}\in k\), \(\rho(B)=-\eta(B)^{-1}I\). Otherwise \(\tr\rho(B)=\eta(B)^{-1}\) and \(\tr(\Lambda(Y)^2)\) equals \(\lambda_K(Y^2)\). Taking the trace of the switch and of its square gives \(a_Y^{-1}=\lambda_K(Y)^{-1}\eta(B)^{-1}\) for the choice
\begin{equation*}
\fitmath{.987\linewidth}{\lambda_K(X)=
 \begin{cases}
 -q^{-1}\tr\Lambda(X),&\overline{X^2/\varpi}\in k^\times,\\
 \tr\Lambda(X),&\overline{X^2/\varpi}\notin k.
 \end{cases}\qquad (m\ {\rm even}).}
\end{equation*}
Here the trace statement about \(\rho\) is the local quadratic type normalization.
To see that the selected sign is realized on the distinguished
weight space, write \(D(v)\) for the determinant-one torus
operator of the plane of \(\rho\), for \(v\in k_2^\times\).
A Teichm\"uller multiplier \([v]\) acts on the two planes by
\(\nu_*([v])D(v)\otimes D(v)\). Indeed its two diagonal
conjugations are the same on the grade quotient, and its
commutation with the full frequency preserves the linear
trace. The remaining scalar follows from
\(\tr D(v)=-1\) off \(k^\times\) and the distinguished trace
of Proposition~\ref{calcs:C2.5} on those elements, with the central
law on \(k^\times\).
Put \(b_0=\overline{B/\varpi}\). The formula
\(\rho(B)=-\eta(B)^{-1}D(b_0)\) gives
\[
 \Lambda(Y)=-\lambda_K(Y)(D(b_0)\otimes I)\operatorname{Swap}.
\]
After dividing out the distinguished character, the invariant
subspace is the sum of the lines of weights
\((\xi,\xi^{-1})\) for all nontrivial characters of
\(k_2^\times/k^\times\), by the omitted-character rule on
each plane. The switch exchanges these lines in distinct pairs
and its torus-weighted square is one there. Thus both signs
occur, also for \(q=2\). If \(v_0^2=b_0\), conjugating the
normalized switch by \(I\otimes D(v_0)\) puts the two torus
operators in symmetric form, giving
\(- (D(v_0)\otimes D(v_0))\operatorname{Swap}\) after
division by \(\lambda_K(Y)\). This is the negative normalizer
sign in the coordinates of \eqref{eq:period-two-middle-schur-sum}.
 Since \(Y/X\) has rational residue, the true scalar on \(Y/X\) and the chosen rule at \(X\) give the same \(a_Y\) throughout \(h<d\). For the quadratic normalization, see \cite[\S\S19.4, 34.4--35]{BHGL2} and \cite[\S\S3.6--3.8]{GerardinKutzko80}.

For \(d\le h<m\), \(Y\) is a unit in the order \(R=\OO_K+\varpi^{h-d}\OO_K X\) and \(B\in\OO_K^\times\), with \(\bar B=\bar Y^2\). We use its integral basis \((1,M,Y,MY)\). The two relevant descriptions of this order differ by an upper block change whose off-diagonal term is \(M_{(s_0-A)(s_0-A^\sigma)/z}\) and whose lower diagonal is \(\varpi^{h-d}(I+\Tr_{K/F}(s_0-A)E_{12})\). In the signed division \(a_i\in\pp^{\min(m-h+v_F(2),\,m-d+1,\,2(m-h))}\), \(b_1\in\pp^{2(m-h)}\), by expanding the two quadratic factors above with \(\varpi^{m-d}X\) in place of \(zX\). Thus \(V-I\in\pp^{m-h}\), and \(J/z\) is integral. In particular \(U\) reduces to the identity when \(h>d\). The indicator from averaging the genuine upper congruence in the order is the last-row congruence in the direct integral and the inverse-first-column congruence in the dual. With \(b=\lfloor m/2\rfloor+1\), these two indicators and the fixed covector/vector bound give exactly \(u\in U_K^{L_0}\), \(L_0=\max(\lceil d/2\rceil,b-(m-h))\), modulo the genuine middle group. We use the full principal congruence of level \(b\) for odd \(m\); for even \(m=2l\) first project on \((1+\varpi^l\End_{\OO_K}R)(1+\varpi^{l+1}\End_{\OO_F}R)\), with its determinant refinement on the \(K\)-linear part.

\proofstep{1}{Sign for \(h<d\)}\hypertarget{proofstep:2781554}{} First assume \(h<d\).  The adapted lattice is still the original one with basis \(1,M,Y_0,MY_0\) below, since \(Y\) is a uniformizer. The projector in odd \(m\) is intrinsic: \(\varpi^b\End_{\OO_F}\OO_D\) and the trace pairing with \(H\) do not change with this integral basis. The transverse projector product has trace \(q^{-2}\). At even \(m\) put \(A_1(k)=\diag(k,I)\), \(A_2(k)=U^{-1}\diag(I,k)U\) for \(k\in1+\varpi^{m/2}M_2(\OO_F)\). Conjugation by \(M_Y\) takes \(A_2(k)\) exactly to \(A_1(M_B k M_B^{-1})\). In the other direction the quotient of \(M_Y A_1(k)M_Y^{-1}\) by \(A_2(k)\) is of grade at least \(m+1\), since \(U-I\) has positive chain grade and the block swap with \(M_B\) shifts the chain by one. Its trace against \(H\) vanishes in the character: the two linear traces agree by the exact block identities and the product of the difference with the second increment has grade at least \(2m+1\). Thus the switch is an actual intertwiner up to one scalar by Schur's lemma. In the dual average its inverse places the tested vector on the second plane, paired with the contragredient test translated by \(-B^{-1}\); the central sign cancels as above. The remaining column and determinant masses multiply to one. For odd \(m\) the mass \(q\) and the unramified sign of the quadratic type give precisely the multiplier \(-q\) in the odd-degree convention. These signs select one extension of the principal and residue characters to \(D^\times\); changing the uniformizer extension by the unramified sign reverses the selected value. Since \(Y/X\) has rational residue, it cannot introduce any further operator. For \(h<d\) the two diagonal-unit phases are checked by the following calculation as well.

\proofstep{2}{Torus phases including the even boundary}\hypertarget{proofstep:2783344}{} The calculation of both torus phases also includes the even boundary \(h=d\).  This part of the integral works also for \(h<d\), with \(L=\lceil d/2\rceil\) in that case and \(L=L_0\) otherwise. Write \(u=1+x\in U_K^L,\ k=M_A(u)\) in the basis \(1,A\), and \(w=m-h,\ D_0=\varpi^{m-d}\). For the direct integral use \(T=\diag(k,I)\), and for the dual use \(T=U^{-1}\diag(I,k)U\) after extracting the fixed \(U\)-value and the field endpoint. The two trace expressions to retain are
\(T-I,\qquad I-T^{-1},\)
respectively. This choice eliminates the boundary correction as a separate calculation.

Indeed take \(Y_0=(M-s_0)(M-s_0^\sigma)/D_0\), a uniformizer. The change of coordinates from \(1,M,Y,MY\) into \(1,M,Y_0,MY_0\) is block upper triangular, with diagonal blocks \(I,(D_0/z)(I+\Tr(s_0-A)E_{12})\) and upper block multiplication by \(c=(s_0-A)(s_0-A^\sigma)/z\) in \(1,s_0\). This follows by subtracting the two monic quadratics before multiplying by \(M\). In the resulting integral coordinates both \(T\)'s are block upper triangular. If the off-diagonal block is \(Z\), the direct matrix with diagonal \((k,I)\) factors off the upper unipotent of entry \(Z\) on the left. The dual matrix with diagonal \((I,k')\) factors off the upper unipotent of entry \(Z(k')^{-1}\) on the left. These are exactly the respective off-diagonal entries of the two trace expressions. Their trace pairing with \(\varpi^m H\) therefore accounts for the entire upper Whittaker character, regardless of the size of \(Z\).

Here are the diagonal error bounds. In \(1,s_0,Y_0,s_0Y_0\) compare the nonidentity diagonal action to the actual \(K\)-linear diagonal operator \(T_0\) of entry \(u\) on that summand. Replacing \(M\) by \(s_0\) in the integral basis costs chain grade at least \(2(m-d)+1\) on the change of basis, since \(M-s_0=D_0 X\). The basis change \(A\leftrightarrow s_0\) and the lower diagonal shear are identity modulo \(\varpi^w\). Denote the combined conjugating matrix on the two coordinates of the summand by \(Q\). For the dual this includes \(V^{-1}\), since \(a_1\) has order at least \(\min(w,m-d+1)\). We use \(w'=\min(w,m-d+1)\) in place of \(w\) for both conjugations. In particular \(L+w'\ge\lfloor m/2\rfloor+1\). The diagonal difference has grade at least
\(\min\{2L+2(m-d)+1,\ 2L+2w'\}\ \ge m+1.\)
It is therefore evaluated by the ordinary law. In its trace one may replace the quotient increment by the difference of increments (in the dual apply this to the inverses and negate). Indeed the terms involving the basis error or \(D_0 X\), multiplied by the further diagonal increment, have grade \(\ge4L+2(m-d)+1>2m\). In the part paired with \(s_0\), the first commutator of \(Q-I\) with the multiplier \(x\) pairs to zero against any other \(K\)-multiplier by cyclicity. All remaining products have ground order \(\ge2L+2w'>m\). The same estimates hold for \(u^{-1}-1\).

The simple character of \(T_0\) is \(\mu(u)\) times the ordinary \(\beta_0\)-trace, since \(2L\ge d\). Thus the two source values, apart from fixed endpoints, are \(\mu(u)\) times the phases obtained by pairing the above trace expressions with \(M/\varpi^m\), less the scalar terms \(s_0x/\varpi^m,\ s_0x/(u\varpi^m)\) respectively under \(\psi_K\). Trace is invariant under all the changes of basis. The first diagonal block of \(M\) and the second of \(UMU^{-1}\) are both \(G\). Therefore after multiplication by \(\eta(u)\) the two summands are exactly
\begin{equation*}
\fitmath{.987\linewidth}{\zeta(u)\psi_K(-C_\zeta x),\qquad
        \zeta(u)\psi_K(-C_\zeta x/u).}
\end{equation*}
For \(h<d\) both are one since \(2L>h\). This calculation is on the torus part before the remaining middle average. Their exact relation is conjugation under \(u\mapsto u^{-1}\) for unitary \(\zeta\). Averaging the upper ordinary digits gives ratio one for odd \(h\); for even \(h>0\) it gives \(G_\zeta^2\), where
\begin{equation*}
\fitmath{.987\linewidth}{G_\zeta=q_K^{-1/2}\sum_{v\in k_2}
 \zeta(1+\varpi^{h/2}\widetilde v)^{-1}\psi_K(C_\zeta\varpi^{h/2}\widetilde v).}
\end{equation*}
In this sum changing the lift changes the two factors inversely. The normalized sum has modulus one by the nondegenerate residue pairing. Indeed \(L_0\le\lceil h/2\rceil\) by \(d\le h<m\). Translate \(x\) in the first summand by \(y\in\pp_K^{\lfloor h/2\rfloor+1}\). The ratio is \(\psi_K(-C_\zeta xy/(1+x))\), so orthogonality forces \(v_Kx\ge\lceil h/2\rceil\). For odd \(h\) the summand is then one. For even \(h\) the two normalized sums are \(\overline{G_\zeta}\) and \(G_\zeta\) by inversion in \(U_K^{L_0}\), giving the asserted quotient. The full upper-companion character supplies the trace before this finite calculation.

\proofstep{3}{Projection and column support for \(d\le h<m\)}\hypertarget{proofstep:2788096}{}  The following details are important when \(h>d\), since the whole congruence group of the order \(R\) need not be inside the original type. They also give one middle calculation for \(h=d\) and \(h>d\). We use the integral coordinates \(1,M,Y_0,MY_0\) just used for the phases. Begin with the compact Whittaker function of the true type, with left functional on the prescribed upper weight, and use its right vector as a variable. To see the upper weight directly, an upper unipotent in \(J\) fixes \(1\), forcing its \(D\)-factor into \(U_D^d\). Its increment therefore has grade at least \(d\) and is \(K\)-linear modulo grade \(m\). Changing to the \(s_0\)-basis costs grade \(\ge d+2(m-d)+1\). In particular the diagonal strictly upper entries have order at least \(\lceil m/2\rceil\), since no nonzero strictly upper residue matrix is a \(k_2\)-multiplier. The \(K\)-linear part of the upper block can be taken as an actual \(K\)-linear unipotent, with determinant one and thus the ordinary \(\beta_0\)-trace; its basis correction paired with another increment is of grade \(>2m\). At grade \(m\) the remaining upper weights are one arrow line for odd \(m\), or the upper lines of the two diagonal planes for even \(m\). Each is a maximal isotropic choice, giving the desired functional. These statements fix the unipotent character with the signed trace of \(M\).

Transport by the upper change of coordinates above, factored as \(\diag(I,(D_0/z)Q_0)n_+(M_c)\), where \(Q_0=I+\Tr(s_0-A)E_{12}\). The resulting middle simple root has coefficient \(z\). Project in \(R\) at level \(b=\lfloor m/2\rfloor+1\) to the trace of \(M\) for \(\phi_m\). For \(m=2l\) include the \(K\)-linear level \(l\) with character \((\mu\circ\det_K)\psi_K(\tr_K(\beta_0(\cdot-1)))\). This is a character since \(M-s_0\in\varpi\End_{\OO_K}R\) and \(l+b>m\); the restrictions agree on the intersection. It is preserved by multiplication by \(Y\). On the residue in the four coordinates, \(K\) acts by two copies of its action in \(1,A\), since \(M-A\in\varpi R\). Thus the extra level consists modulo level \(b\) of two-by-two blocks of multipliers. At this level one can equivalently use the full trace character corrected by the scalar determinant refinement on the linear residue matrix. That correction is independent of a lift by ordinariness at level \(b\), and is invariant under conjugation by \(\GL_2(k_2)\) since determinant and trace are.

In coordinates after the shear \(n_+(M_c)\) factor the projection group in upper, diagonal, lower block order. The diagonal factors act on the raw vector by the stated scalar. At level \(l\) this follows by lifting each diagonal multiplier and using the diagonal error bounds above with \(L=l\). Lower factors after weighting have physical grade \(\ge 2b+1\) at level \(b\), and \(\ge2l+1\) at level \(l\); they act by the full ordinary trace. Hence only upper averaging remains. At the identity it leaves the Whittaker value unchanged. At either triangular evaluation it gives exactly the indicator obtained by moving the upper factor to the left. In particular on \(k=M_A(u)k_1\), \(k_1\) in the test congruence group of level \(\lceil m/2\rceil\), the upper phase tests the last row of \(k-I\) directly and the first column of \(k^{-1}-I\) dually, with multiplier \(z\) (the dual shear \(V\) fixes \(e_1\)). The ordinary level \(b\) forces precision \(\lceil m/2\rceil-(m-h)\). In even degree the additional upper multipliers at level \(l\) test all two residue coordinates, since the first column and the last row of a multiplier each parametrize that full space. This gives precision \(b-(m-h)\); the \(k_1\)-digit is invisible since \(m-h>0\). The fixed covector or vector on the remaining triangular expression gives the other bound \(\lceil d/2\rceil\): its lattice degree is zero and the multiplier differs from one in grade at least \(d\). Conversely at these cutoffs the diagonal laws just proved and the free upper translations give the claimed cells. For the dual with middle columns one can apply the same test term by term after the lower projection computed next, since it changes neither diagonal modulo level \(l\).

The first-row lower detector with entries of order \(b\) cuts the column to level \(\lceil m/2\rceil\) by self-duality, independently of the torus variable. For odd \(m\) this has volume one, and the action at the unit \(Y\) preserves the original upper line with the distinguished scalar. For even \(m=2l\) work on the projected space. Divide every operator at level \(l\) by its full linear phase, writing \(W_4(Z)\) for its normalized value. Multiplication gives the cocycle
\(\bar\psi_F(\tr(\bar s_0ZZ'))\) by the product expansion modulo \(\pp^{2l+1}\). This includes the case \(2\ne0\) in \(F\), since the normalized value of a lift of the zero residue is the identity. For off-diagonal block operators the linear radical acts trivially after normalization. Write \(P_+,P_-\) for the averages of the upper and lower such operators over their semilinear parts. The column ranges over the \(q^2\) upper digits with zero first column, of mass \(q^{-1}\) each. These give precisely one representative of each semilinear part because a multiplier with zero first column vanishes. The linear phase there is one. Thus the integrated right operator is \(qP_+\). Modulo \(\varpi\), \(M_Y\) has blocks \(0,-M_B,I,0\), so
\(M_Y^{-1}\,qP_+=qP_-\, M_Y^{-1}\)
as operators. Here \(J/z\) vanishes in the residue even when \(h=d\) by the preceding bounds. This order of operations permits the field action to be taken on the original vector.

Put \(c_0=\bar c=\bar Y\in k_2^\times\), with the residue of \(Y\) taken in \(D\). On the two original diagonal planes use identical normalized operators \(W(v)\) for semilinear \(v\) of a single residue copy of \(k_2\). Write \(D_c\) for the action of \(c_0\) in the contragredient test after division by its residue character, with value identity on rational units and trace \(-1\) otherwise. The same normalization works on each plane. The upper linear refinements agree since \(\zeta\) is ordinary on \(U_K^l\). The action of \(Y\) on the true type is \(\lambda_K(Y)(D_c\otimes D_c)\), by the distinguished trace and scalar principal units. It remains to compress \(qP_-\). For a semilinear digit \(y\), conjugation of its lower block by \(n_+(M_c)\) gives
\begin{equation*}
\fitmath{.987\linewidth}{\begin{pmatrix}c_0 y&-c_0 y c_0\\y&-y c_0\end{pmatrix}.}
\end{equation*}
Factor the normalized operator in upper, diagonal, lower order. The lower one acts trivially after normalization by the weighted grade bound. The upper one acts trivially on the left, also after torus translation since \(L+l+(m-h)>m\). The cocycle from the upper times lower product is the one needed to invert the first diagonal operator: the common exponent up to sign is \(\tr(\bar s_0 c_0 y c_0 y)\). Thus the compression on the two compact planes is
\begin{equation*}
\fitmath{.987\linewidth}{q^{-1}\sum_y W(c_0 y)^{-1}\otimes W(y c_0)
   =(I\otimes D_c^{-1})\,\operatorname{Swap}\,(I\otimes D_c).}
\end{equation*}
Indeed \(y c_0=c_0^{-1}(c_0 y)c_0\) and the \(q^2\) plane operators form an orthogonal matrix basis with squared norm \(q\). Multiplying by the field inverse gives \(\lambda_K(Y)^{-1}(I\otimes D_c^{-2})\operatorname{Swap}\). Since \(\bar B=c_0^2\), the second operator pairs with the translated test at \(B^{-1}\); after extracting \(\eta(B)^{-1}\) they are contragredient. The switch places the tested plane in exactly the dual position. More explicitly the direct average projects the first plane and test onto their canonical pairing, the dual average projects the second and test after the switch. Taking identical unit weight vectors on both planes and the dual weight vector on the test gives \(1/q\) in each case by matrix orthogonality. The other plane evaluates to one. All unnormalized linear terms cancel by the exact diagonal coefficient \(G\) against the opposite test, including torus products with the middle digit since \(M_A(u)\) commutes with \(G\). This proves the same signed result at and above \(h=d\) without a separate boundary contraction.

\proofstep{4}{The two standard factors over \(K\)}
We give the calculation also for the period-one residual
type used below. Let \(\pi_0\) have ordinary coefficient
\(\beta_0\) in a quadratic type field \(D/K\), and write
\(\lambda_0\) for the scalar action on \(K^\times U_D^1\).
In period one, \(D=L\), let \(r\) be the integral depth of
\(\pi_0\), allowing \(r=0\) with any integral frequency.
For a scalar character \(\alpha\) of depth \(e>\operatorname{depth}\pi_0\)
take an ordinary coefficient \(C_\alpha\) and put
\(A_\alpha=\beta_0+C_\alpha\). Then
\(A_\alpha/C_\alpha\in U_D^1\). Put \(G_\alpha=1\) for odd
\(e\), and for even \(e\) use the sum of step~2 with
\(\alpha,C_\alpha,e\) in place of \(\zeta,C_\zeta,h\).
We claim
\begin{equation}\label{eq:mix-dominant-standard}
 w_K(\pi_0\alpha)=\lambda_0(A_\alpha)^{-1}
 \alpha(N_{D/K}A_\alpha)^{-1}
 \psi_K(\Tr_{D/K} A_\alpha)\,G_\alpha^2 .
\end{equation}

Compare with the twist of the spherical \(1\boxplus1\).
In period two take the two inverse ordinary characters on
\(1+P_B^{e+1}\) with coefficients \(A_\alpha,C_\alpha I\).
Here the trace has depth at least \(\lceil(e+1)/2\rceil\)
and the determinant of the increment has depth at least
\(e+1\). The annihilator is \(P_B^{-e}\), so the dual
cosets have the common group \(1+P_B^e\). The old type
is ordinary throughout this group since \(e\ge d\),
including equality. In period one instead use
\(K_{\lfloor e/2\rfloor+1}^{(2)}\) over \(K\), with dual
cosets of \(K_{\lceil e/2\rceil}^{(2)}\). Again the original
type is ordinary there since \(\lceil e/2\rceil\ge
\lfloor r/2\rfloor+1\). At depth zero this is just invariance
under the first congruence subgroup.

In either case the two determinants have the same valuation.
At \(1+Z\) in the common group the factor
\(\psi_K(\tr_K(\beta_0 Z))\) cancels the inverse old
coefficient, leaving
\(\psi_K(C_\alpha\tr_K Z)\alpha(\det_K(1+Z))^{-1}\)
on both sides. The reference integral is nonzero and its
factor is \(w_K(\alpha)^2\). The rank-one Tate integral gives
\(w_K(\alpha)=\alpha(C_\alpha)^{-1}\psi_K(C_\alpha)G_\alpha\).
Thus the two reference endpoint factors cancel, giving
\eqref{eq:mix-dominant-standard}. This keeps the phase
\(\psi_K(2C_\alpha)\) also at \(e=d\).

Return to the period-two type. For \(h<d\) use the single
coset \(\gamma_1(1+P_B^d)\) for the first factor:
\(\det_K Z\) has depth at least \(d>h\), so the scalar
twist is ordinary on the initial group, which is also
the group of the dual coset since \(r_0=2d-1\).
This gives \(\lambda_0(\gamma_1)^{-1}\zeta(N\gamma_1)^{-1}
\psi_K(\Tr\gamma_1)\), using the full field character here.
For \(h\ge d\) use \eqref{eq:mix-dominant-standard} with
\(\alpha=\zeta\), including \(h=d\).
For the other factor set \(\delta=\mu/\mu^\sigma\) and
\(\alpha_2=\delta\zeta^\sigma\), of depth \(m\ge d\).
Its coefficient \(C-C^\sigma+C_\zeta^\sigma\) gives
\(A_{\alpha_2}=\gamma_2\). If \(m\) is even, \(h<m\)
makes \(\zeta^\sigma\) ordinary on \(U_K^{m/2}\), hence
\(G_{\alpha_2}=G_\delta\). Now
\(\delta^\sigma=\delta^{-1}\), \(\delta(-1)=1\), so
Tate duality gives \(w_K(\delta)^2=1\). The coefficient
\(C-C^\sigma\) has trace zero and its \(\delta\)-value is
\(\mu(-1)\). Thus \(G_{\alpha_2}^2=1\) in either parity.

Put \(U_1=N_{D/K}((M-A)/z)\) and \(U_2=N_{D/K}(M-A^\sigma)\).
Then \(N_{D/K}Y=U_1U_2\), \(B=U_1U_2^\sigma\), and
\[
 \zeta(U_1)\alpha_2(U_2)=\mu(N_{D/K}Y)\eta(B).
\]
The two additive traces multiply to the signed unipotent
factor already displayed.

The norm identities now combine the two rank-two field values. With \(\lambda_K\) the full field character of \(\pi_K\), the common central value on both sides is
\begin{equation*}
\fitmath{.987\linewidth}{\omega_\Pi(\varpi)^{m+t}\omega_{\tau_\eta}(\varpi)^{2(m+t)}
\,\lambda_K(Y)^{-1}\eta(B)^{-1}\,
\psi_F(-2a_1/\varpi^m)\!
\begin{cases}
G_\zeta^2,& d\le h,\quad h\ {\rm even},\\
1,&\text{otherwise}.
\end{cases}}
\end{equation*}
Indeed \(\gamma_1\gamma_2=\varpi^{-(m+t)}Y\). The scalar norms of the two coefficients have denominators \(\varpi^{2t},\varpi^{2m}\), respectively, giving the two central-character powers. Transport from \(\psi_F(\varpi^{-m}\,\cdot)\) contributes \(8m\) to the spectral Swan, the change to the two weighted bottom basis vectors subtracts \(4(m-t)\), and the determinant shell subtracts \(2v_K(B)\). Since \(v_K(B)=1\) for \(h<d\) and zero otherwise, these are the asserted exponents. The equalities at general additive character follow by the common determinant.

Conjugate two presentations of the extended quartic type.
In the kernel of the determinant valuation the pro-\(2\)
radical is \(J^1\), with quotient \(k_2^\times\). Its Teichm\"uller
complements are conjugate by \(J^1\), so we may identify \(K\)
up to Frobenius. Its centralizer in \(J\) is \(J_B\), with
\(J_B^1=J_B\cap J^1\). The scalar character on \(J_B^1\), the
distinguished residue weight and the value at \(\varpi\) are
therefore intrinsic. The extracted characters differ at most by
\(\nu\circ\det_K\) for an unramified sign \(\nu\), since
\(v_K(\det_K X)=1\) and \(v_K(\det_K\varpi)=2\).
For a second scalar choice \(\mu'\) the relative twist
\(\mu'/\mu\) has Swan \(<d\). Otherwise one would obtain a
residual representation of even Swan
\(2\Sw_K(\mu'/\mu)>r_0\), by the unequal breaks over \(K\).
Thus the residual Swans agree and \(\eta=\mu^{-1}\) is a low
test in both presentations. The quotient of their arithmetic
products is \(\nu(\varpi)^{r_0+2m}\). Both equal the same
compact integral, so \(\nu=1\).

Conversely identify two equal lower types up to conjugacy.
Their subgroup \(J_B\) determines the period-two chain over
\(K\) up to translation. Indeed a determinant-odd element
interchanges the vertices of the corresponding edge in the
tree of \(\GL_2(K)\). Two distinct fixed edge midpoints would
force a fixed vertex, impossible by parity. Thus the underlying
\(F\)-chain and \(P\) agree. Proposition~\ref{calcs:C2.5}
recovers \(J,J^1,H^1\). On \(J_B^1\) the simple character is
the given lower character. On \(1+P^{m+1}\) it is determined
by the same restriction, since for \(Z=Z_0+Z_1\in P^{m+1}\)
with linear and semilinear parts one has
\(1+Z_0\in J_B^1\) and \(\tr_F(HZ_1)=0\).
The Heisenberg representations thus agree. By Schur's lemma
their extensions differ by a character of \(J/J^1\). The
distinguished weight and central value leave just the sign
on degree one. Changing it negates the normalized coefficient
at \(X\) in the low test, so exactly one choice gives the
required comparison for the prescribed lower character.
\end{proof}

\begin{lemma}[Construction of period-one types at positive residual depth]\label{calcs:C2.8}
In the unramified quartic tower, the recursive type construction gives an actual extended maximal simple quartic type for every pair of depths \(0<r<m\) with primitive residual leading coefficient over \(k_2\), without a parity or separation assumption. Its multiplicity space recovers the full residual rank-two type, including the field action.
\end{lemma}
\begin{proof}
For completeness, the mixed-characteristic candidate in the entire unramified tower can be constructed without a parity or separation assumption. Put \(b_u=\lceil u/2\rceil,\ c_u=\lfloor u/2\rfloor+1\), \(C=\End_K(L)\) in this paragraph, and let \(A_F=\End_F(L)\) with the respective integral orders. For a depth-\(r\) residual coefficient \(\beta\) with primitive leading residue over \(k_2\), the commutator with \(H=a+\beta\) acts on \(\OO_L\sigma_L^i\) by \(H-H^{\sigma_L^i}\). Its valuation is \(-m\) for \(i\) odd, \(-r\) for \(i=2\). Thus the recursive type groups are \(H^1=U_L^1U_C^{c_r}U_{A_F}^{c_m},\ J^1=U_L^1U_C^{b_r}U_{A_F}^{b_m},\ J=L^\times J^1\), where the powers refer to the principal congruence subgroups of the maximal orders. The commutator calculation also shows that the approximant is precisely the central scalar \(a\in K\) at the outer stage.

Write \(g=g_0+g_1\sigma\) in \(K\)-linear and semilinear parts, with \(g\in\GL_2(\OO_K)U_{A_F}^{b_m}\). The sole error in multiplying the \(K\)-linear parts is \(g_1h_1^\sigma\), of depth at least \(2b_m\). Hence \(g\mapsto g_0\bmod\varpi^{2b_m}\) is a group homomorphism there; extend centrally on \(\varpi\). It carries \(J\) into the quotient of the rank-two residual inducing group. Because \(r+1\le 2b_m\), its full extended type \(\Lambda_0\) factors through that quotient on units. Tensor the pullback of \(\Lambda_0\) with the normalized outer extension for \(\mu\) from the tame-source calculation. On \(H^1\) the resulting character has coefficient \(a+\beta\) at the deep level and is the genuine recursive character on the \(K\)-linear factor. The semilinear part has trace zero against \(\beta\). On \(J^1\) the pure semilinear lifts generate the full endomorphism algebra of the outer Heisenberg factor when \(m\) is even and a scalar algebra when \(m\) is odd; the relative Heisenberg stays irreducible on \(U_L^1U_C^{b_r}\). The tensor product therefore gives the extension of the prescribed maximal simple type. Restriction to the multiplicity space for the outer factor, after its prescribed action is divided out, recovers the residual type, including its full field action. This constructs the candidate even in the ranges whose matching integral requires a separate computation. See \cite[\S6.5, pp.~120--121]{BushnellTypes} for the simple-character recursion.
\end{proof}

\subsection{Matching integrals at odd and even depths}

\begin{proposition}[Matching tests at odd outer and residual depths]\label{calcs:C2.9}
Let \(F\subset K\subset L\) be the unramified quadratic tower.
Let \(\mu\) be a character of \(K^\times\) of odd depth \(m\) with
nonscalar leading residue over \(F\). Let \(\theta\) be a character of
\(L^\times\) of odd depth \(0<r<m\) with leading coefficient outside
\(k_2\). Put \(\Gamma=\theta(\mu\circ N_{L/K})\).
For \(\eta=\mu^{-1}\zeta\) with \(0\le h=\Sw_K\zeta<m\),
the associated period-one quartic type satisfies
\[
 \eps_F(s,\Pi\times\tau_\eta,\psi_F)
 =\prod_{\gamma\in\{1,\sigma\}}\varepsilon_L\bigl(s,\Gamma(\eta^\gamma\circ N_{L/K}),\psi_F\circ\Tr_{L/F}\bigr),
 \qquad a_F=8+4\bigl(m+\max(r,h)\bigr).
\]
\end{proposition}
\begin{proof}

The regular leading residue of \(\theta\) prevents cancellation at \(h=r\). The result includes, for example, every matching test at \((m,r)=(3,1)\) over \(\mathbf Q_2\). For the inducing type use \(b=(m+1)/2,\ j=(r+1)/2\), with \(J=L^\times(1+\varpi^j M_2(\OO_K))(1+\varpi^bM_4(\OO_F))\). Choose ordinary coefficients \(C\) of \(\mu\) and \(\beta\) of \(\theta\). The character is the rank-two one for \(\Ind_{L}^{K}\theta\) times \(\mu\circ\det_K\) on the first two factors, and it has ordinary coefficient \(H=C+\beta\) on the last. These are the genuine recursive type groups: on the \(K\)-linear complement of \(L\) the commutator has level \(r\), while on the two \(K\)-semilinear conjugate directions it has level \(m\). Both stages have odd level. The full \(L^\times\)-label is \((-1)^{v_L}\Gamma\), by the local unramified quadratic type over \(K\). Hence the prescribed central character is the determinant of \(\Ind_{L}^{F}\Gamma\). See \cite[\S3]{GerardinKutzko80} for the quadratic normalization and \cite[Chapter~3]{BK} for the simple-character recursion.

We use the preceding signed companion matrices with \(M=\varpi^m H=s_0+\varpi^{m-r}c_0\), \(\bar c_0\notin k_2\), \(A=s_0-\varpi^m C_\zeta\), \(t=\max(r,h)\), \(z=\varpi^{m-t}\), \(Y=g_A(M)/z\), \(B=\Phi_M(A)/z^2\). The two exact trace identities, the central sign at \(-M_B^{-1}\), and the two norm identities hold in \(L\) as before. Here \(Y\) and \(B\) are always units. For \(h\le r\) the residue of \(Y\) is a nonzero rational multiple of \(\bar c_0+\overline{\varpi^r C_\zeta}\), outside \(k_2\). The four chart vectors \((1,M,Y,MY)\) form an integral basis of \(\OO_L\). Its change from a true \(K\)-split basis is the identity modulo \(\varpi^{m-r}\) in the two within-line coordinates. At \(h>r\) they form a basis of \(\OO_K+\varpi^{h-r}\OO_L\) and the upper ordinary projection is the one used in the odd period-two calculation.

For \(h\le r\) the fixed last covector or first vector absorbs the field factor in \(1+\varpi^jM_2(\OO_K)\), using the unramified trace pairing. In the compact upper group the \(K\)-linear diagonal increments are in \(\pp^b\), since a nonzero strict \(2\)-by-\(2\) upper digit cannot be a field multiplication; the lower-left \(K\)-linear increment has depth at least \(j+m-r\). The determinant error involving the upper \(K\)-increment vanishes since \(2j+m-r=m+1\). These bounds give the true Whittaker character at all three roots. The direct quotient is \(N_2M_{U_K^j}K_b^{(2)}\) and the dual quotient is its right translate by \(-M_B^{-1}\). Modulo \(\pp^{m-r}\), the upper shear \(J/z\) is multiplication by \(-(a_0+a_1A)/z\), and \(V\equiv I\). Transport of \(u\in U_K^j\) to the \(K\)-linear torus differs at depth \(j+m-r\ge b\), whose second-order error has depth \(2j+m-r=m+1\). The full toral value is \(\mu(u)\psi_K(-C_\zeta(u-1))=\eta(u)^{-1}\) on both diagonals. The ordinary column has self-dual volume one in the scaled additive character, and the two torus measures cancel.

For \(h>r\) set \(e=m-h\), \(L_0=\max(j,b-e)\). The upper projector on the order \(\OO_K+\varpi^{h-r}\OO_L\) imposes the row and inverse-column congruences of depth \(b-e\). Both quotient sums are on \(U_K^{L_0}/U_K^b\). In the compact basis the lower diagonal coefficient differs from multiplication by \(s_0\) in depth \(m-r\); the trace comparison with the upper diagonal is valid because \(2j+(m-r)=m+1\). The remaining trace against the conjugacy commutator is zero by cyclicity, and its quadratic error has depth \(2L_0+2e\ge m+1\). The toral terms are exactly \(\zeta(u)\psi_K(-C_\zeta(u-1))\), \(\zeta(u)\psi_K(-C_\zeta(1-u^{-1}))\). They give quotient one for odd \(h\), \(G_\zeta^2\) for even \(h\). Since \(Y\) and \(B\) are units, the spectral Swan is \(8m-4(m-t)=4(m+t)\). At the central point the integral has value
\begin{equation*}
\fitmath{.987\linewidth}{\omega_\Pi(\varpi)^{m+t}\omega_{\tau_\eta}(\varpi)^{2(m+t)}
\,\Gamma(Y)^{-1}\eta(B)^{-1}\psi_F(-2a_1/\varpi^m)
\begin{cases}G_\zeta^2,&h>r\text{ even},\\1,&\text{otherwise}.\end{cases}}
\end{equation*}
On the Weil side the two characters of \(L^\times\) have depths \(t,m\). Their one-coset Tate values give precisely the displayed field and trace terms for odd \(t\). If \(h>r\) is even, the full normalized middle refinement for \(\theta(\zeta\circ N_{L/K})\) is \(-G_\zeta^2\). Indeed the lower character \(\theta\) is ordinary at this middle digit. Expanding the norm on \(1+\varpi^{h/2}\OO_L\), the remaining weight is \(Q_\zeta(\tr v)\bar\psi_K(-\alpha N v)\), \(\alpha=\overline{\varpi^h C_\zeta}\ne0\). The square \(G_\zeta^2\) is the identical sum for the split two-dimensional residue algebra. For each trace and norm the two algebras together count two roots, also when the root is repeated. Summation in the norm therefore makes the sum of their normalized values zero. In this parity \(m+t\) is odd, so the unramified sign in \(\omega_\Pi(\varpi)=-\Gamma(\varpi)\) gives exactly this minus sign. The two unramified induction constants multiply to one. This completes the equality over every dyadic field.
\end{proof}

\begin{lemma}[Even residual depth at odd outer depth]\label{calcs:C2.10}
The two-factor comparison of Proposition~\ref{calcs:C2.9} remains valid when the outer depth \(m\) is odd and the positive residual depth \(r<m\) is even. Thus, at odd outer depth, it holds for every positive residual depth in the unramified quartic tower, with the genuine residual finite action retained.
\end{lemma}
\begin{proof}
Write \(r=2j\). The quartic type here extends the genuine rank-two type for \(\theta\) on the \(K\)-linear group by the outer ordinary character. Its field action at a unit of \(L\) with residue outside \(k_2\) can be a non-scalar operator. The following computation keeps that operator.

First take \(h\le r\), including \(h=r\). Put \(z=\varpi^{m-r}\), \(C'=(M-A)/z\), \(C_2=M-A^\sigma\), \(Y=C'C_2\), \(U_1=N_{L/K}C'\), \(U_2=N_{L/K}C_2\). The residue of \(C'\) generates \(k_4/k_2\), and \(C_2\) has \(K\)-rational residue. Write \(\Lambda_0\) for the lower extended type, \(\Lambda_1=\Lambda_0(\zeta\circ\det_K)\) and \(\pi_1\) for its compact induction. For \(g\in1+\varpi^jM_2(\OO_K)\), changing from the true split basis \((1,A,Y,AY)\) to \((1,M,Y,MY)\) conjugates \(g\) to \(E\). The quartic diagonal action is \(\mu(\det_Kg)\Lambda_0(g)\psi_F(\tr_FH(E-g))\). Indeed the change is \(I+O(\varpi^{m-r})\); first factor out its \(K\)-linear part. The two occurrences of the remaining semilinear change have linear depth \(j+2(m-r)\), and multiplication by \(g^{-1}-I\) makes the trace error have depth \(2j+2(m-r)>m\). The omitted purely semilinear traces vanish identically. The change by the \(K\)-linear part is ordinary for the residual type and has unchanged determinant. This proves the stated action and identifies the upper line with the rank-one Whittaker weight for \(\pi_1\) at coefficient \(C'/\varpi^r\).

Both torus cells use \(U_K^j\) and the ordinary column has volume one as above. In \((1,Y)\) let \(D_1(u)\) be the top diagonal with entry \(u\). The dual translation is its conjugate by \(M_Y\), by the signed companion identity. After the scalar torus terms cancel, the two compact coefficients are those of \(\Lambda_1(D_1(u))\) and of \(\Lambda_4(Y)^{-1}\Lambda_1(D_1(u))\) on the same upper weight. In fact \(Y=d_0+d_1C'\), where \(d_0=-zN_{L/K}C'\) and \(d_1=A-A^\sigma+z\Tr_{L/K}C'\) is a unit. Passage to \((1,C')\) introduces the upper entry \(d_0(1-u)/d_1\) of depth \(j+m-r>j\). Its ordinary character cancels the linear trace of the diagonal entry of \(C'/\varpi^r\) in the old basis. As \(C_2\) has \(K\)-rational residue, the remaining dual operator is \(\mu(NY)^{-1}\theta(C_2)^{-1}\zeta(U_1)\Lambda_1(C')^{-1}\). The compact quotient still present is exactly the \(\GL_2(K)\times\GL_1(K)\) functional equation for \(\pi_1\): in its companion basis the direct cell is \(U_K^j\), the dual cell is its translate by \(-U_1^{-1}\), and the upper entry is \(\Tr_{L/K}C'\). The direct coefficient vanishes on each nonzero grade-\(j\) diagonal digit by commutation with the upper Lagrangian, and equals one on \(U_K^{j+1}\), so the direct integral is positive. Its quotient recovers the full lower rank-two epsilon factor, including its even midpoint. The remaining factors give the odd-depth single-coset high Tate factor by \(NY=U_1U_2,\ B=U_1U_2^\sigma\) and the signed trace identity. The conductor remains \(8+4(m+r)\).

If \(r<h<m\), the same projected order as in the preceding proof has \(\bar Y\in k_2^\times\). Thus \(Y\) acts scalarly even on the genuine lower Heisenberg space. The putative grade-\(j\) toral contribution for \(u-1=\varpi^jx\) with \(\bar x\ne0\) vanishes on both cells. The residual class is \(\bar x E_{11}\) or \(\bar x E_{22}\); commutation with \(yE_{12}\) contributes a nontrivial character for some \(y\in k_2\) because the lower coefficient is primitive over \(k_2\). Here one tests grade \(j\) only if \(j+m-h\ge b\);
otherwise the row and inverse-column conditions already
exclude it. In the former case the coordinate error is
ordinary at this grade and the residual commutator is
unchanged. Indeed a change of depth \(m-h\) alters its
product with the other grade-\(j\) digit only in depth
\(2j+m-h>r\). Hence the exact lower cutoff becomes \(\max(j+1,b-(m-h))\). Above it all residual operators are ordinary, \(2(j+1)+(m-r)>m\), and the trace and split/nonsplit midpoint computations in the preceding section apply. The resulting conductor is \(8+4(m+h)\).
\end{proof}

\begin{proposition}[Matching tests at even outer depth]\label{calcs:C2.11}
For the period-one type in the unramified quartic tower, the two-factor matching formula holds for every even outer depth \(m\ge2\), every positive residual depth \(r<m\) with primitive leading coefficient over \(k_2\), and every matching depth \(0\le h<m\). The Swan conductor is \(4(m+\max(r,h))\), and the equality includes the signed local constant.
\end{proposition}
\begin{proof}
Write \(m=2l\). The outer Heisenberg module at the repeated quadratic leading residue has two diagonal planes and an additional off-diagonal module. The following gives the latter's actual contribution. It is needed when the residual field unit has degree four over \(k\).

Write \(s_0=\overline{\varpi^m a}\), \(V=M_2(k_2)\sigma\). The normalized operator of the digit \(B\in M_2(k_2)\) is obtained by dividing its genuine operator by the \emph{full} ordinary linear trace of the lift, including the lower coefficient when a different integral basis is used. The multiplication rule is the cocycle \(\bar\psi_K(s_0\tr(BC^\sigma))\). Every lift of the same digit gives the same normalized operator, since the remaining cross terms have depth at least \(2l+1\). On the odd torus \(k_4^\times\) use the extension of these operators with determinant one, tensor the genuine lower type, and prescribe the uniformizer by its lower type. This is the diagonal normalization above. Indeed on \(k_2^\times\) the normalized one-plane torus is the regular representation of \(k_2^\times/k^\times\) minus its trivial character after removing its field character; its determinant is one. On the off-diagonal Schrödinger model the diagonal torus permutes the lower translations of the upper-invariant vector, again with determinant one. Uniqueness on the odd cyclic groups follows because the outer dimension \(q^4\) is a power of two. This also prescribes the nonrational residue \(L\)-unit action used below.

First let \(h\le r\), \(j=\lceil r/2\rceil\), \(D_0=m-r\), and use \(Y=g_A(M)/\varpi^{D_0}\), \(B=\Phi_M(A)/\varpi^{2D_0}\). Both are units, \(y=\bar Y\notin k_2\), and \(\bar B=N_{k_4/k_2}y\). The genuine \(K\)-linear diagonal torus before the last middle digit runs over \(U_K^j/U_K^l\). The two quotient shells follow from the fixed last covector and first vector as above. Their unit errors have depth \(j+D_0\ge l+1\). If \(r=2j\), the possibly audible term of depth \(2j+D_0=m\) is semilinear and has trace zero. After factoring the linear part of the basis change, the surviving linear error has depth \(j+2D_0\), and its product with the inverse-denominator error has depth \(2j+2D_0>m\). These estimates apply unchanged at \(h=r\), since the residue of \((M-A)/\varpi^{D_0}\) is still primitive over \(k_2\). Finally \(l+j>r\) makes the lower part harmless when a toral lift passes a normalized outer operator.

On a surviving column, its depth-\(l\) upper matrix is unipotent with zero simple-root entry, hence fixes the generic vector. Its full column has self-dual volume \(q\). The exact conjugacy of the two diagonal embeddings by \(M_Y\) and Schur orthogonality on the true quadratic test leave the outer factor \(q\langle T_y^{-1}T_{\diag(\bar B,1)}x,x\rangle\). Here \(T\) is the normalized finite outer action and \(x\) its unit upper vector. In this chapter the Hermitian form is linear in its first variable. In the grouped basis \((1,M,Y,MY)\), the character of an upper cross-block \(\varpi^l Z\) equals its full linear trace, with exponent \(\varpi^{D_0}(\varpi^l Z)_{21}\) at \(\psi_m\). In particular its normalized weight is one. In true split coordinates the difference from a pure semilinear lift of the same digit can have nontrivial ordinary character. Dividing each lift by its own trace removes the difference, because the inverse-denominator error has depth \(2l+D_0>m\). This justifies taking the upper off-diagonal weight trivial even when \(r\ge l\). We check the diagonal weights, including their phases.
Put \(s=\varpi^m a\) before reduction, and for \(z\in k_2\)
write \(u_z=1+\varpi^l\widetilde z\) with an integral lift in
\(K\). On either diagonal plane the normalized multiplier
character and that of the opposite test are respectively
\[
 R_s(z)=\mu(u_z)\psi_K(-\varpi^{-l}s\widetilde z),
 \qquad
 R_{-A}(z)=\eta(u_z)\psi_K(\varpi^{-l}A\widetilde z).
\]
The lower type is ordinary at level \(l\) since \(2l>r\);
its contribution has already been removed with the full trace.
The product above is one by \(s-A=\varpi^m C_\zeta\) and
the ordinary law of \(\zeta\) at \(l\), valid even for \(h=r\).
In the residue basis \(1,\bar A\), the direction \(xE_{12}\)
is the map \(z'\mapsto b(z'-z'^\sigma)\) with
\(b=x/(\bar A-\bar A^\sigma)\in k\). Its multiplier and
semilinear parts have zero mixed trace. Thus the prescribed
upper line has semilinear weight \(R_s(b)^{-1}\) on both
planes, with the reciprocal weight on the test. This also
specifies the lines when the individual refinements take
fourth roots of unity.

For the finite coefficient identify the \(k_2\)-space with its companion basis \((1,y)\). Then \(y^{-1}\diag(\bar B,1)=n(\Tr_{k_4/k_2}y)\,w\), with \(w\) the exchange matrix over \(k_2\). Put \(J_0=w,\ T=B'J_0\) for a semilinear digit \(B'\). The determinant-one group acts by \(T\mapsto gT(g^\sigma)^t\). With \(\mathcal H=\operatorname{Herm}_2(k_2/k)\), write \(V=\mathcal H\oplus d_0\mathcal H\) for a \(d_0\in k_2\) of trace one. On each of these Lagrangians the cocycle splits by \(\bar\psi_F(\Tr_{k_2/k}(s_0)\det T)\), and on the second with coefficient multiplied by \(Nd_0\) in Hermitian coordinates. These splittings are invariant, so \(\SL_2(k_2)\) acts by permutations in the Schrödinger model on \(\mathcal H\). This identifies the genuine normalized torus quotient as well. The lifts of \(y\) and \(\diag(\bar B,1)\) have a common scalar part, the square root of \(\bar B\) in \(k_2^\times\), times odd-order special-linear elements. The determinant-one normalizations agree with their permutation lifts and the common scalar cancels. Equivalently the projective commutator with the scalar has both odd order and order dividing \(q^4\).

To compute the matrix coefficient, the upper Lagrangian in \(B'\)-coordinates has diagonal entries in \(k\), free upper entry in \(k_2\), and lower entry zero. Its normalized character is trivial on the upper entry and symmetric in the two diagonal entries. In the model on \(\mathcal H\) the vector \(x\) has constant modulus on the \(q^3\) matrices with lower-right entry zero and vanishes elsewhere. Indeed the translation projection is that entire hyperplane, and the kernel is the line \(d_0 kE_{11}\), with trivial character. In particular \(x(0)\ne0\). Upper unipotents preserve this character and fix \(x\) by evaluation at zero. The supports of \(x\) and \(wx\) meet in the \(q^2\) matrices with both diagonal entries zero. The common diagonal translations act transitively there and have identical characters on the two vectors, which agree at zero. Therefore
\begin{equation*}
\fitmath{.987\linewidth}{\langle T_y^{-1}T_{\diag(\bar B,1)}x,x\rangle
     =\langle wx,x\rangle=\frac{q^2}{q^3}=\frac1q.}
\end{equation*}
The column volume has now canceled exactly. For odd \(r\) the first remaining lower factor is the ordinary character calculation. For even \(r\) it is the actual \(\GL_2(K)\times\GL_1(K)\) integral computed in the odd-top-depth argument using the basis \((1,C')\); the upper entry after conjugating the diagonal unit has
depth at least \(j+D_0>j\), as verified in
Lemma~\ref{calcs:C2.12}. In particular the complete even lower factor is retained at \(h=r\). The opposite scalar factor has even break \(m\). Its midpoint after squaring is one because the refinement on \(U_K^l\) agrees with the one for \(\mu/\mu^\sigma\), whose anti-invariant coefficient has trace zero. The exact upper trace \(\psi_F(-2a_1/\varpi^m)\), the field norms and the two central-character powers combine just as in the preceding signed calculation. This proves the two factors for \(h\le r\). 
To compare with \cite[Lemma~2.2]{ImaiTsushima23}, the Hermitian
form on the digit space is \(h(B,C)=\tr(BC^\sigma)\).
Put \(s=s_0,\ e=s+s^\sigma\ne0\). In the Heisenberg group with
\(z+z^\sigma=h(B,B)\) and cross term \(h(B,C)\), use the section
\(z=(s^\sigma/e)h(B,B)\). Its defect is
\(\Tr_{k_2/k}(s h(B,C))/e\), giving exactly the above cocycle
at central character \(u\mapsto\bar\psi_F(eu)\). The action
\(B\mapsto gB(g^\sigma)^{-1}\) preserves the form and this
section. The cited trace is real, so the determinant on every
odd cyclic subgroup is trivial by pairing inverse weights.
This identifies its torus actions with the normalized ones used here.

If \(r<h<m\), use \(R=\OO_K+\varpi^{h-r}\OO_L\). Now \(c=\bar Y\in k_2^\times\) and \(\bar B=c^2\). On the off-diagonal module the normalized action of \(c\) is the permutation by \(c/c^\sigma\); it fixes the upper-invariant vector. After the real upper unipotent is removed on the left, the remaining lower off-diagonal entries have depth \(l+h-r\ge l+1\). Thus this extra module acts by the identity and the two diagonal planes have exactly the finite operators in the period-two column calculation. More explicitly the column digit \(v\) and the middle test digit \(w'\) act by \(W(v)^{-1}\otimes W(w')W(c^{-1}vc)\) after the full trace has been removed. The cross term from multiplying upper and lower blocks has depth \(2l\) and gives precisely the indicated Weyl multipliers. Summing the \(q^2\) column digits of mass \(1/q\) gives the conjugate of interchange by \(I\otimes D_c\); the final Schur average equals the direct \(1/q\). For odd \(r\) the earlier unit cutoff is \(\max((r+1)/2,l+1-(m-h))\). For even \(r\) it is \(\max(r/2+1,l+1-(m-h))\): the missing grade-\(r/2\) diagonal coefficient vanishes by the residual upper commutator on each side, as \(\bar Y\in k_2\). Both cutoffs retain every digit of the low Tate midpoint. The two earlier torus weights are the signed \(u-1\) and \(1-u^{-1}\) weights already computed.

The physical result has field term \(\Gamma(Y)^{-1}\eta(B)^{-1}\), signed unipotent phase and central-character powers \(m+h,\,2(m+h)\), with \(G_\zeta^2\) at even \(h\). On the arithmetic side the higher character on \(L\) has an even midpoint of \(-1\), by the split/nonsplit norm count and the square-one midpoint for \(\mu/\mu^\sigma\). The lower character adds \(-G_\zeta^2\) only for even \(h\). These signs give precisely the sign of \(\omega_\Pi(\varpi)^{m+h}\). The two unit shells yield Swan \(4(m+h)\). This completes the local comparison for all matching tests on the stated period-one defining sequences.
\end{proof}

\begin{lemma}[Matching integrals below the residual depth]\label{calcs:C2.12}
For the normalized period-one type in the unramified quartic tower, every matching test with \(0\le h\le r<m\) gives the product of the two residual arithmetic factors, with the full finite Bessel term when \(r=0\). The resulting Swan conductor is \(4(m+r)\).
\end{lemma}
\begin{proof}
We use \(a=\lceil m/2\rceil,\ b=\lfloor m/2\rfloor+1\) and, for \(r>0\), \(j=\lceil r/2\rceil,\ D=m-r\). The two type groups follow by the three commutator valuations above, since the integral endomorphisms of the unramified field split into its four Frobenius components over \(\OO_L\) already modulo \(\varpi\). For the indicated pullback the kernel at level \(2a\) acts trivially on the residual type, including \(r=m-1\). The linear component of the outer extension on a \(K\)-linear unit is the determinant twist by \(\mu\) times its normalized residue operator, with the prescribed central uniformizer. To see explicitly that the normalized operator exists in even degree, use the Hermitian model above on \(\SL_2(k_2)\). Both splittings are invariant, so its action is by actual permutations, of determinant one by perfectness. The scalar subgroup \(k_2^\times\) has odd order. Choose its Heisenberg intertwiners of determinant one by rescaling a generator of that order, using \((q^4,q^2-1)=1\). They commute with the special linear group since the projective commutator is a character of that perfect group. This gives the full action, since every determinant has a unique square root in \(k_2\). On the diagonal torus it agrees with the two normalized planes and the permutation of the off-diagonal translations by determinant uniqueness. This also provides an intrinsic construction for the tame case. No finite unitary trace theorem is needed.

For \(r>0\), \(Y\) generates the residual extension over \(k_2\). The last covector in the direct integral and the first vector in the dual absorb the unit of \(L\) modulo \(\varpi^j\), since multiplication and the perfect trace pairing identify the primitive vectors and covectors with the units. After stripping the upper block the tested diagonal belongs to \(N_2 M_{U_K^j}K_a^{(2)}\), using \(j+D\ge b\) to change the diagonal basis. The terminal test column has the same cutoff \(a\) by the ordinary lower detector at level \(b\), and volume \(q^{m+1-2a}\). Put \(y=-kM_B^{-1}\) after removing the column.
Since \(U=P_0(-M_B^{-1})M_Y\), the exact identities are
\[
 \begin{aligned}
 k'&=M_B k M_B^{-1}, & y&=-M_B^{-1}k',\\
 U^{-1}\diag(I,k)U&=M_Y^{-1}\diag(k',I)M_Y, &
 P_0(y)&=U M_Y^{-1}\diag(k',I).
 \end{aligned}
\]
For \(k=M_u k_1\), conjugation fixes \(M_u\) and preserves
Haar probability on \(K_a^{(2)}\). We make this substitution
in the full compact average on each cell of
Proposition~\ref{calcs:C2.7}. Conjugation need not preserve
the upper subgroup. Thus the quotient volume is unchanged,
and the two operators to be paired in the dual have the
field inverses on the left of their common variable \(k'\).
The linear phase is unchanged since \(M_B\) commutes with
\(G\). On \(K_a^{(2)}\) the full traces cancel against the test by the first diagonal block \(G\) of \(M\). At even \(m=2l\) the scalar refinements on the multiplier digit are inverse since \(2l>h\). Write \(v\) for the unit vector of the first plane,
and \(x=v\otimes x'\) for the upper vector including
the other factors of the outer module. After removal of
the linear phases denote the first-plane operators by
\(D(\kappa)\), \(\kappa\in k_2\sigma\), and the normalized
one-plane torus action by \(T_B\). The dual test contributes
the conjugate of the coefficient at \(T_B^{-1}D(\kappa)\)
after removal of \(\eta(B)^{-1}\), in unitary normalization.
In fact, writing \(E_v(w)=\langle w,v\rangle\), Schur orthogonality gives
\[
 q^{-2}\sum_{\kappa}
 D(\kappa)v\,
 \overline{E_v(T_B^{-1}D(\kappa)v)}
 =q^{-1}T_Bv .
\]
Indeed the average of the projectors onto \(D(\kappa)v\)
is scalar by the plane commutator pairing and has trace one.
Thus the direct average is \(1/q\) and the dual average
puts \(T_{\diag(\bar B,1)}\) to the right of \(T_y^{-1}\)
with the same coefficient \(1/q\). The upper column fixes the right weight. This gives exactly the volume times coefficient in the preceding proof. In its Hermitian coordinates the two diagonal translations \(u,v\in k\) project on the common support to the off-diagonal coordinate \(d_0^\sigma u+d_0v\), a bijection since \(d_0+d_0^\sigma=1\). This verifies the transitivity and the positive sign \(1/q\), also at \(q=2\). The two cells thus have identical outer factors at either parity, with the negative test scalar cancelled by the functional equation.

For clarity one can retain the lower rank-two coefficient for both parities of \(r\). In the notation \(C',C_2,U_1,U_2\) above use the split basis \(1,A,Y,AY\) and change to \(1,M,Y,MY\). The scalar correction to \(\mu(u)\) from the transported first diagonal, after multiplying by \(\eta(u)\), leaves the factor
\begin{equation*}
\fitmath{.987\linewidth}{\zeta(u)\psi_K\bigl(- C'_{11}(u-1)/\varpi^r\bigr),\qquad C'_{11}=-d_0/d_1}
\end{equation*}
beside \(\Lambda_0(D_1(u))\), where \(d_0,d_1\) now denote the coefficients in \(Y=d_0+d_1C'\). Indeed the full first block is \(G\), while the split block pairs with \(A+\varpi^D C'_{11}\). Factoring the linear part of the basis change first makes the only possible term at \(2j+D=m\) semilinear with zero trace. The linear errors use \(2j+2D>m\) and \(2j+D>r\) in the outer and residual actions respectively. More precisely, in the \(C'\)-basis put
\[
 P=\begin{pmatrix}1&d_0\\0&d_1\end{pmatrix},\qquad
 \delta=C'_{11}(u-1).
\]
Here \(d_0=-\varpi^D U_1\) has valuation \(D\) and \(d_1\)
is a unit. For \(u\in U_K^j\) one has
\[
 P D_1(u)P^{-1}=n(\delta)D_1(u)
             =D_1(u)n(\delta/u),\qquad v_K(\delta)\ge j+D.
\]
The upper weight in the \(Y\)-basis has coefficient
\(\varpi^{-r}/d_1\), the lower-left entry of the frequency
there. Since \(P n(x)P^{-1}=n(x/d_1)\), it is the usual
weight at \(\psi_K(\varpi^{-r}\,\cdot)\) in the companion
basis. In the direct coefficient the left upper phase cancels
the displayed additive correction. In the dual use the right
factor \(n(\delta/u)\) on the vector, keeping the field
operator on the left. It is ordinary since \(j+D\ge j+1\);
its phase agrees with the direct one because
\(v_K(\delta/u-\delta)\ge 2j+D>r\). Hence both variable
coefficients use \(\Lambda_1(D_1(u))\) in that basis, where
\(\Lambda_1=\Lambda_0(\zeta\circ\det_K)\) is the twisted
residual type.
We make the remaining functional equation explicit. Put
\(T_1=\Tr_{L/K}C'\), \(U_1=N_{L/K} C'\), and take \(M_{C'}\)
in the basis \(1,C'\). Then
\[
 \begin{pmatrix}0&1\\-u/U_1&0\end{pmatrix}
       =n(T_1)M_{C'}^{-1}D_1(u).
\]
In the lower \(\GL_2(K)\times\GL_1(K)\) integral the last
row in the direct cell forces the field multiplier to be
one modulo \(\pp_L^j\), by the primitive trace covector.
In the dual cell multiply on the right by \(M_{C'}\) and
use the fixed first vector. This gives \(u\in U_K^j\) on
both sides, with translation by \(-U_1^{-1}\) in the dual.
These cells have the same multiplicative measure. The direct
coefficient is one for odd \(r\), and the indicator of
\(U_K^{j+1}\) for even \(r\) by the upper commutator.
Both coefficients are constant on the cosets used in the
quartic average: \(a\ge\lfloor r/2\rfloor+1\) and the first
diagonal frequency is zero.

Write \(E(g)\) for the matrix coefficient of \(\Lambda_1(g)\)
on this unit upper vector. With \(\pi_1=\pi_0\zeta\), the
functional equation at \(\psi_K(\varpi^{-r}\,\cdot)\) gives
\[
 \frac{\int_{U_K^j} E(M_{C'}^{-1}D_1(u))\,d^\times u}
      {\int_{U_K^j} E(D_1(u))\,d^\times u}
   =\psi_K(-\varpi^{-r}T_1)\,
       \omega_{\pi_1}(\varpi)^{-r}w_K(\pi_1).
\]
In particular this is the full lower factor even when \(h=r\)
is even. No linearization of \(\zeta\) on \(U_K^j\) occurs.

The unit \(C_2\) has residue in \(k_2^\times\). Hence the
field operator at \(Y^{-1}\), after extracting
\(\Lambda_1(C')^{-1}\), supplies
\(\mu(NY)^{-1}\theta(C_2)^{-1}\zeta(U_1)\).
Multiplication by \(\eta(B)^{-1}\) leaves
\(\theta(C_2)^{-1}\alpha_2(U_2)^{-1}\), with
\(\alpha_2=(\mu/\mu^\sigma)\zeta^\sigma\), by the two norm
identities in Proposition~\ref{calcs:C2.7}. The central powers
are \(\omega_{\pi_1}(\varpi)^{m+r}\) since
\(\omega_{\tau_\eta}(\varpi)=-\eta(\varpi)\) and
\(\omega_\Pi(\varpi)=\omega_{\pi_0}(\varpi)\mu(\varpi)^2\).
The lower quotient removes the power \(r\) and the low
additive trace. What remains beside \(w_K(\pi_1)\) is
\[
 \omega_{\pi_1}(\varpi)^m\theta(C_2)^{-1}
       \alpha_2(U_2)^{-1}\psi_K(\varpi^{-m}\Tr_{L/K} C_2).
\]
This is \(w_K(\pi_0\alpha_2)\) by
\eqref{eq:mix-dominant-standard} with \(A_{\alpha_2}=\varpi^{-m}C_2\):
the squared refinement is one and
\(\alpha_2(\varpi)=\zeta(\varpi)\).
The spectral change is \(8m-4D=4(m+r)\).

For \(r=h=0\) use Lemmas~\ref{calcs:C2.3} and~\ref{calcs:C2.4},
including the finite Whittaker projector there.
Substituting \(1/(dv)\) gives the claimed factor since \(\lambda_{L/K}=-1\) for conductor ideal \(\pp_K\). The two row volumes have exponents \(1-m-2b=-2m,-2m-1\) at odd and even \(m\) respectively, and the compressed exchange at even \(m\) removes the extra \(q\).
\end{proof}

\begin{lemma}[Matching integrals above the residual depth]\label{calcs:C2.13}
For the normalized period-one type in the unramified quartic tower, every matching test with \(0\le r<h<m\) has the full signed arithmetic factor and Swan conductor \(4(m+h)\). This includes a wild matching twist of a depth-zero residual type; the case \(r=h=0\) is the separate finite Bessel comparison.
\end{lemma}
\begin{proof}
\proofstep{1}{Compact comparison for wild matching twists}\hypertarget{proofstep:2830672}{}  We treat \(r=0\) and \(r>0\) in one chart, retaining the finite cuspidal representation when \(r=0\). Write \(\pi_K=\mu\pi_0\) with \(\pi_0\) attached to \(\theta\) in the unramified quadratic extension \(L/K\), and \(b=\lfloor m/2\rfloor+1,\ a=\lceil m/2\rceil,\ w=m-h,\ D=m-r\). Thus \(D>w\ge1\). We use \(M=s_0+\varpi^D c_0\) as above. At \(r=0\) choose any \(c_0\in\OO_L\) of residue outside \(k_2\). Its role is to give a flag and a finite Whittaker character. The type on the residual quotient is the finite cusp.

Put \(Y_0=(M-s_0)(M-s_0^\sigma)/\varpi^D\), and start in the basis \(1,M,Y_0,MY_0\). At \(r=0\), in \(1,s_0,Y_0,s_0Y_0\) the finite character on the upper \(K\)-block \(u\) is \(\bar\psi_K(\bar u/(\bar s_0-\bar s_0^\sigma))\), the trace against \(c_0\) there. It is nontrivial. The change of basis \(I+\varpi^D T\) preserves this prescription. In fact the ordinary correction for conjugating a \(K\)-linear upper unipotent \(n\) pairs \([T,n]n^{-1}\) with \(s_0\), which gives zero by cyclicity. The same is true of the correction to the linear trace. Products with positive-depth increments have depth \(>m\). On the strictly upper entries within the two blocks no nonzero residue multiplier is strictly upper, so their depths are at least \(a\). At even \(m\) take the two identical upper lines and the upper off-diagonal invariants of the normalized outer representation. Integral \(K\)-linear upper unipotents fix these invariants as in the tame calculation. This gives the raw Whittaker vector at \(r=0\). For \(r>0\) use the same true flag with the residual upper weight at level \(\lceil r/2\rceil\). The \(K\)-linear part of the basis conjugation preserves determinant, and the semilinear error paired linearly with \(M\) has zero trace. Errors from two such changes and two increments have depth \(2D+2\lceil r/2\rceil>m\). At even \(r\) the \(K\)-linear error is ordinary for the residual type, with quadratic error of depth \(2\lceil r/2\rceil+D>r\) for that type. Thus the normalized upper weight is obtained by the same trace calculation even when \(2\lceil r/2\rceil+D=m\).

Now \(Y=g_A(M)/\varpi^w\) has residue \(c=(s_0-A)(s_0-A^\sigma)/\varpi^w\bmod\varpi\) in \(k_2^\times\), \(\bar B=c^2\), and \(1,M,Y,MY\) span \(\OO_K+\varpi^{h-r}\OO_L\). The change to the raw coordinates is exactly the upper shear and the diagonal weighting in the period-two proof with \(D_0=\varpi^D,\ z=\varpi^w\). The characteristic polynomial differs from \(g_A^2\) by \(g_A\) times an affine polynomial of depth at least \(w+1\) and a remainder of depth at least \(2w\). Indeed expand the two conjugate quadratic factors about \(A,A^\sigma\). The changes of each root in a given pair coincide modulo \(\varpi^{w+1}\), and the sum has depth at least \(w+1\) since the residue characteristic is two. In particular \(J/z\) vanishes modulo \(\varpi\) and \(\bar M_Y\) exchanges the blocks up to \(-\bar B\).

We use the ordinary projection at \(b\) and, if \(m=2l\), the additional \(K\)-linear projection at \(l\) in these weighted coordinates. Its middle scalar law is the determinant correction for \(\mu\) times the full linear phase as in the period-two projection. Indeed \(M-s_0\in\varpi\End_{\OO_K}(\OO_K+\varpi^{h-r}\OO_L)\) and every physical lower block gains \(h-r\ge1\) in valuation. Each diagonal at level \(l\) has basis correction of depth at least \(l+w\ge b\), and \(2l>r\). The upper average retains the value one. The direct and dual cuts, after translating the dual by the negative endpoint, are therefore exactly the row and inverse-column conditions of depth \(b-w\) in the period-two proof. In both cases the compact test supplies a multiplier \(u\) times a level-\(a\) increment. The fixed last covector or first vector on the triangular expression forces the central valuation zero and then the determinant forces \(v_K(u)=0\). For \(r>0\) the field factor of the raw compact support is absorbed modulo level \(\lceil r/2\rceil\) by that covector or vector, since its residue is nonzero and the unramified trace pairing is perfect. Thus \(u\equiv1\) to at least that precision. At \(r=0\) and \(b-w\le0\), the diagonal basis error for any unit is ordinary since \(w\ge b\). Both finite coefficients then vanish unless \(\bar u=1\), by conjugating the nontrivial upper character by the diagonal. The field endpoint has scalar residue \(c\), and neither the middle column nor the middle test changes the finite residual factor. At \(r=2j>0\) the potential grade \(j\) with \(j+w\ge b\) instead vanishes by the commutator with \(yE_{12}\) on the residual Heisenberg space. Its nonzero diagonal difference pairs nontrivially with some \(y\) because \(\bar c_0\) generates \(k_4/k_2\).

Consequently the common torus domain is \(U_K^{\ell_0}\) with
\(\ell_0=\max(\lfloor r/2\rfloor+1,b-w)\le \lceil h/2\rceil .\)
Indeed \(r\le h-1\) gives the first bound and
\(b-w=h+1-\lceil m/2\rceil\le\lceil h/2\rceil\)
gives the second, including \(h=m-1\).
On this domain both diagonals act by the ordinary residual law,
since \(2\ell_0>r\). The two trace expressions \(T-I\) and \(I-T^{-1}\) in the period-two proof apply verbatim. The bounds for replacing the basis, linearizing the quotient after that replacement, and dropping the nonlinear terms in the diagonal conjugation are respectively \(\ell_0+w\ge b,\ 2\ell_0+D>m,\ 2\ell_0+2w>m\). The remaining first commutator pairs to zero by cyclicity. Hence the two torus sums have quotient one at odd \(h\) and \(G_\zeta^2\) at even \(h\), including \(h=1\). They are nonzero by the translation argument there. The middle column for \(m=2l\) gives \(qP_+\), moved to \(qP_-\) by \(M_Y^{-1}\). Its lower translations have physical depth \(l+h-r\ge l+1\). The upper translations are harmless on the left since \(\ell_0+l+w>m\). The resulting switch on the two identical planes and the test gives \(1/q\) on both integrals as proved there. At odd \(m\) the column has volume one. This also gives sufficiency of the cuts without assuming that the weighted order is maximal.

It remains to identify the quotient over \(K\). Both scalar
depths \(h,m\) exceed \(r\), so apply
\eqref{eq:mix-dominant-standard} to \(\zeta\) and
\(\alpha_2=(\mu/\mu^\sigma)\zeta^\sigma\). Their respective
endpoints are \((M-A)/\varpi^m\) and
\((M-A^\sigma)/\varpi^m\). After multiplication by
\(\varpi^h,\varpi^m\) they are units of \(L\) with residues
in \(k_2^\times\). On such units the two lower scalars equal
the values of \(\theta\), also for the finite cusp at \(r=0\).
Thus the same norm identities give
\(\Gamma(Y)^{-1}\eta(B)^{-1}\). The powers of the uniformizer
give \((\omega_{\pi_0}(\varpi)\zeta(\varpi)^2)^{m+h}\),
including the unramified sign since
\(\omega_{\pi_0}(\varpi)=-\theta(\varpi)\).
The high squared refinement is one and the other is
\(G_\zeta^2\) for even \(h\), one otherwise. The trace identity
gives the two signed upper phases, and the determinant shells give
Swan \(4(m+h)\). This also removes dependence on the auxiliary
integral frequency at \(r=0\).
\end{proof}

\subsection{Disjoint residues and the reference factor}

\begin{lemma}[Disjoint quadratic residues at odd depth]\label{calcs:C2.14}
Let the period-two quartic source have odd integral depth \(m\) and residual Swan conductor less than \(2m\). A same-depth unramified quadratic test whose signed leading orbit is disjoint from that of the source has the full arithmetic local factor, Swan conductor \(8m\), and Artin conductor \(8+8m\).
\end{lemma}
\begin{proof}
Keep the period-two source of depth \(m=2b-1\), residual Swan \(2d-1<2m\), \(D/K\) ramified quadratic, and put \(\delta=m-d\). Let \(\tau_\eta\) be the unramified-quadratic test at the same depth with nonscalar ordinary coefficient \(-A/\varpi^m\). Assume the orbit of \(\bar A\) in \(k_2\) is disjoint from the orbit of \(\bar s\), the leading residue of the quartic source. We use \(M=s+\varpi^\delta X\), where \(X=\varpi^d\beta_0\) is a uniformizer of \(D\). Now \(Y=g_A(M)\) and \(B=\Phi_M(A)\) are units without division by a power of \(\varpi\). For the additive character of conductor \(\pp_F\), put \(a_1=2\Tr_{K/F}A-\Tr_{D/F}M\). The compact answer is
\begin{equation*}
\fitmath{.987\linewidth}{\omega_\Pi(\varpi)^{2m}\omega_{\tau_\eta}(\varpi)^{4m}
 \lambda_\Pi(Y)^{-1}\eta(B)^{-1}\psi_F(-2a_1/\varpi^m)
 q_F^{\,8m(1/2-s_{\rm RS})}.}
\end{equation*}
Here \(s_{\rm RS}\) is the complex variable; \(\lambda_\Pi\) is the field label on the distinguished weight. The comparison is independent of the remaining choice of sign on a \(D\)-uniformizer. The test requires two distinct residue orbits, so it is empty when \(k=\mathbf F_2\).

For the support calculation use \(Y_0=g_s(M)/\varpi^\delta=X(s-s^\sigma+\varpi^\delta X)\) and the physical basis \((1,M,Y_0,MY_0)\). The order \(\OO_K+\varpi^\delta\OO_KX\) has basis \((1,M,\varpi^\delta Y_0,\varpi^\delta MY_0)\). At level \(b\) its endomorphism order has diagonal increments of depth \(b\), upper increments of depth \(b-\delta\), and lower increments of depth \(b+\delta\). Its character \(k\mapsto\psi_F(\varpi^{-m}\tr(M(k-1)))\) is multiplicative since \(2b=m+1\). Upper-block elimination leaves a lower factor in the physical level \(b\), where the raw seed has this very character. Probability projection therefore integrates only the upper block \(V\in\varpi^{b-\delta}M_2(\OO_F)\), with inverse weight \(\psi_F(-\varpi^{\delta-m}V_{21})\), and has value one at the identity. Conjugating a diagonal block through this average gives the exact indicators \(\mathbf r_2(g-I)\in\pp^b\) and \((g^{-1}-I)e_1\in\pp^b\) respectively. Their annihilator exponent is \(m+1-\delta-(b-\delta)=b\), also when \(b-\delta<0\).

Before projection, a surviving top or bottom diagonal block fixes the last covector or first vector after the left upper factor is stripped. In a decomposition \(M_e(1+W)\) of the type element, \(W\in\frP^d\). In the first-vector case \(e^{-1}-1\in\pp_D^d\). For the last covector \(\ell\), its equality on the entire lattice chain gives \(\ell(\pp_D^{i+v_D(e-1)})\subset\ell(\pp_D^{i+d})\) for all \(i\). These nonzero ideals decrease and \(\ell(\pp_D^{i+2})=\varpi\ell(\pp_D^i)\), which forces \(v_D(e-1)\ge d\). Absorb the field factor in the principal group. In the split basis its diagonal entries are field multiples of depth \(\lceil d/2\rceil\) plus level-\(b\) matrices; change of basis costs at least \(d+2\delta+1\ge m+1\) in the period-two radical. Thus \(g\in N_2M_{U_K^{\lceil d/2\rceil}}K_b\) before imposing the two indicators. For \(u=u_0+u_1s\) the last row of \(M_u\) is \((u_1,u_0+\Tr(s)u_1)\), and the first column of \(M_{u^{-1}}\) consists of its two coordinates in \((1,s)\). Each indicator forces \(u\in U_K^b\). Conversely the projected vector is nonzero on \(N_2K_b\) by its right character and its value at one. The changes of basis on the dual side are integral upper unipotents normalizing \(N_2\) and \(K_b\). Since \(Y\) preserves the order and the distinguished field weight, the two actual shells are \(N_2K_b\) and \(-N_2K_b M_B^{-1}\). The column has self-dual volume one. The signed companion identity contributes \(\psi_F(-2a_1/\varpi^m)\); the central minus sign of the test cancels the sign in the functional equation.

For the arithmetic check both lower twists \(\pi_0\mu\eta\) and \(\pi_0\mu\eta^\sigma\) have break \(m\). The ordinary matrix coefficient of each twist on \(1+\varpi^bM_2(\OO_K)\) is given by \(\varpi^{-m}(M-A^{\sigma^i})\), invertible after multiplying by \(\varpi^m\). Its Godement--Jacquet transform has a single coset because \(m+1-b=b\). Set \(U_i=N_{D/K}(M-A^{\sigma^i})\) for \(i=0,1\). The relations \(N_{D/K}Y=U_0U_1,\ B=U_0U_1^\sigma\) give the two test field values in the displayed answer. The two additive traces sum to \(-2a_1\). Each lower factor has Swan \(2m\) over \(K\); their inductions give Swan \(8m\) and conductor \(8+8m\) over \(F\). This proves the full local factor for this first family of noncancelling tests.
\end{proof}

\begin{lemma}[Disjoint quadratic residues at even depth]\label{calcs:C2.15}
The disjoint-leading-orbit comparison of Lemma~\ref{calcs:C2.14} holds also at even integral depth \(m\). It gives the unsquared local factor, Swan conductor \(8m\), and Artin conductor \(8(m+1)\) for every same-depth test of nonscalar unramified quadratic leading residue disjoint from the source orbit.
\end{lemma}
\begin{proof}
Let \(m=2l,\ b=l+1,\ 2d-1<2m\), with the same disjointness hypothesis and signs as in the odd case. Put \(M=s+\varpi^{m-d}X,\ Y=g_A(M),\ B=\Phi_M(A)\) and \(t=s-s^\sigma\). For the additive character of conductor ideal \(\pp_F\) the compact calculation gives
\begin{equation*}
\fitmath{.987\linewidth}{\frac{\varepsilon_F(s_{\rm RS},\Pi\times\tau_\eta,\psi_F)}
{\varepsilon_F(s_{\rm RS},\tau_\mu\times\tau_\eta,\psi_F)^2}
 =\omega_0(\varpi)^{2m}\lambda_\Pi(Y)^{-1}\mu(g_A(s))^2
 \eta\!\left(B/g_s(A)^2\right)^{-1}
 \psi_F\!\left(2\Tr_{D/F}\beta_0\right).}
\end{equation*}
We use the parabolic reference \(\tau_\mu\boxplus\tau_\mu\) on \(K[E_*]/(E_*^2)\) with \(M_*=s+E_*/t\), so \(g_s(M_*)=E_*\). The two integral orders modulo \(\varpi\) are \(k_2[\epsilon]/(\epsilon^2)\) with \(\bar M=\bar s+\epsilon/\bar t\), also when \(m=d\), since the square of the residual uniformizer is in \(\varpi\) times its integral order. The upper-generic vector for the ordinary character on \(K_b\) therefore generates the same finite middle module on the two sources. Here are the details of its normalization. Divide the operator of \(1+\varpi^l Z\) by its full linear trace at \(M\) or \(M_*\). The residue cocycle on \(M_4(k)\) is \(\bar\psi_F(\tr(\bar MZW))\), whose radical is \(k[\bar M]\) of dimension four since \(1\) is cyclic. We construct the initial subspaces before comparing the
resulting finite modules. Use the cyclic basis
\(1,M,g_s(M),Mg_s(M)\) for the order, and its counterpart for
\(M_*\). Write \(K_i=1+\varpi^i M_4(\OO_F)\) and \(\theta_i\)
for the ordinary character of \(K_b\) at the respective frequency
\(M_i\), \(i\in\{\mathrm{src},*\}\).

On the source take the two diagonal planes of the genuine
quadratic type with label \(\mu\), with their identical upper
weights. For period two these are the two diagonal grade-\(m\)
planes of Proposition~\ref{calcs:C2.7}. For period one use the
upper off-diagonal invariants of Lemma~\ref{calcs:C2.4} and
the residual Whittaker vector. Here are the bounds for transporting
this tensor. Write \(M=s+Z\), \(Z=\varpi^{D_0}c\), with
\(D_0=m-d\) in period two and \(D_0=m-r\) in period one.
Set \(\delta=1,0\) in these two cases, respectively.
In the split basis \(1,s,\epsilon,s\epsilon\), now with
\(\epsilon=g_s(M)\) in the order, we have
\[
 \epsilon=(s-s^\sigma+\Tr_{P/K}Z)Z-N_{P/K}Z,\qquad
 v_K(N_{P/K}Z)\ge 2D_0+\delta .
\]
Here \(P\) denotes the quartic field. The coefficient of \(1\)
in \(Z\epsilon\) in the \(K\)-basis \(1,\epsilon\) belongs to
\(\pp_K^{2D_0+\delta}\), by the quadratic equation of \(Z\).
Thus the cyclic-to-split change is lower block unipotent modulo
\(\pp\) with upper-right block in \(\pp^{2D_0+\delta}\), and
so is its inverse. A block-lower increment of level \(l\) in the
cyclic basis has, after transport to the physical basis using
\(\varpi^{-D_0}\epsilon\), upper and lower cross entries of
depths at least \(l+D_0+\delta\) and \(l+D_0\).
These are ordinary in period one since \(D_0\ge1\), and in
period two their chain grades are at least \(m+2D_0+1\),
including \(D_0=0\). The diagonal digits are unchanged. After
division by the full linear trace the lower increment therefore
acts trivially and the two diagonal actions are exactly the
normalized plane actions. Products with an ordinary correction
have invisible trace, by \(l+b>m\) in period one and the
grade bound \(m+(m+1)>2m\) in period two. Projection to
\(\theta_{\mathrm{src}}\) commutes with these block-lower
operators. It is nonzero at the upper vector by the upper-block
elimination of Lemma~\ref{calcs:C2.14} and injective on this
tensor by irreducibility of the two planes.

On the reference let \(P^-\) be the lower block parabolic.
For a vector \(v\) in the two quadratic types use the section
supported on \(P^-K_b\) with
\[
 f_v(pk)=\delta_{P^-}^{1/2}(p)
  (\tau_\mu(p_{11})\otimes\tau_\mu(p_{22}))v\,\theta_*(k).
\]
The two diagonal blocks of \(M_*\) are \(M_s\) and the
upper-right block is zero, so the laws agree on the intersection.
Write \(\phi_m=\psi_F(\varpi^{-m}\,\cdot)\). On sections compactly
supported modulo \(P^-\) in its open cell the Whittaker functional
is obtained by integrating the two quadratic functionals at
\(f_v(n_+(Z_1))\) against \(\phi_m(-(Z_1)_{21})\,dZ_1\).
It extends to the induction by exactness of twisted unipotent
coinvariants. Indeed any finite sum of defining relations is
killed by character averaging over a compact open subgroup
containing all the translating elements, also on the open cell.
Here \(n_+(Z_1)\in P^-K_b\) exactly for \(Z_1\in\pp^b M_2(\OO_F)\),
by the first block row. The two phases cancel on that lattice,
leaving its positive volume on the two normalized upper vectors.
This constructs the same block-lower tensor inside the reference.

The radical \(k[\bar M]\) is contained in the block-lower
subgroup, and its normalized scalars agree on these tensors.
The block-lower subgroup has index \(q^4\) on the middle
quotient. The generated spaces have dimension at most
\(q^4q^2=q^6\), while every simple module at this radical
character has dimension \(q^{(16-4)/2}=q^6\). Hence each is one
copy of the same module. The strictly upper digits meet the
radical trivially since a multiplier killing the first cyclic
vector is zero. They form a Lagrangian by the Hessenberg shape
and dimension six. Projecting to their normalized trivial weight
keeps the value at one by left equivariance. Its line and dual
functional are unique, so the normalized matrix coefficients
agree. This proves the finite comparison directly by uniqueness with the specified radical character.

To identify the two field operators, put \(v=g_A(s)\),
\(Y=g_A(M)\), \(Y_*=g_A(M_*)\), and let \(D_\mu\) denote the
normalized diagonal plane action. On the source \(Y/v\)
is a principal field unit and acts by its prescribed scalar.
For period two the action at \(v\), after division by its field
label, is \(D_\mu(\bar v)\otimes D_\mu(\bar v)\) by the
distinguished-trace calculation in
Proposition~\ref{calcs:C2.7}. For period one the lower
representation at \(v\) is central and the permutation of
off-diagonal translations by \(\bar v/\bar v^\sigma\) fixes
the upper-invariant vector. This gives the same two normalized
operators, including for the tame lower type.
On the reference
\[
 Y_*/v=1+\frac{g_A'(s)}{v(s-s^\sigma)}E_* .
\]
This acts by a lower block unipotent. The unit \(Y_*\)
normalizes \(K_b\) and preserves \(\theta_*\), so its action
on the section is read by evaluation at one. The two diagonal
actions are those at \(v\) and the lower unipotent contributes
one. Consequently the field operators divided by
\(\lambda_\Pi(Y)\) and \(\mu(v)^2\) agree on the initial
tensor, also when \(\bar v\in k^\times\). Here the period-one
field label on this unit is \(\Gamma(Y)\). They agree on all
translates because both field units commute with their full
coefficients and have the same residue in the cyclic order. For the actual integrals put \(Y=g_A(M)\) and use the
companion basis \(1,M,Y,MY\), and likewise for \(M_*\). The
changes from the preceding cyclic bases are identical upper
unitriangular matrices, since \(g_A-g_s\) is affine. They
preserve the ordinary projection and the upper weight under
transport. On both sources the support calculation in
Proposition~\ref{calcs:C1.2} applies with \(\ell=m,\ k=l\)
in its notation. Indeed it uses only the right upper and
ordinary laws, the companion blocks and the invertibility of
the resultant, all of which hold here. The last row is
\((0,1)\bmod\pp^b\) and the determinant is \(1\bmod\pp^l\).
The commutator with \(I+\varpi^l xE_{12}\) kills the remaining
first diagonal digit. The ordinary integral is the positive
volume of \(N_2\backslash N_2K_b^{(2)}\).
The dual column has self-dual volume \(q\), with trivial upper
character. For the dual variable \(-k_2 M_B^{-1}\), average
over \(K_l^{(2)}\) and conjugate \(k_2\) by \(M_B\) as in
Lemma~\ref{calcs:C2.12}. Its quotient volume and column
volume are the same for both polynomials. The two test
multipliers have identical reduction, so the conjugated digits
agree and their quotient is principal. After the inverse-first-column cut the two integrands agree pointwise on their respective translates of \(N_2K_l\), including their zeros, after inserting the two relative field values and \(\eta(B/g_s(A)^2)^{-1}\). The polynomial identities give the linear trace \(\tr(M_A(k-I))\) on each dual digit. Their upper phases have quotient \(\psi_F(2\Tr_{D/F}\beta_0)\), since the two coefficients \(2\Tr A-\Tr M\) differ by \(-\varpi^m\Tr_{D/F}\beta_0\). The test representation's central sign occurs on both sides. This proves the displayed compact quotient.

We give the lower calculation also for the subsequent
unequal-depth comparison. Over \(K\) let \(\pi_0\) have
residual coefficient \(y\) in the quadratic field \(P\) and
let \(\theta\) be a character of depth \(n\) strictly above
the depth of \(\pi_0\). Allow either period, using the
chosen integral generator for \(y\) in depth zero.
Put \(\psi_{K,n}=\psi_K(\varpi^{-n}\,\cdot)\) and write
\(w_{K,n}\) for the central epsilon value at this character.
Let \(u\) be \(\varpi^n\) times an ordinary coefficient of
\(\theta\), \(T=\varpi^n y\) and \(E=u+T\). Thus \(u\) is a
unit and \(T\in\pp_P\). Write \(\lambda_0(E)\) for the
scalar on the residual inducing space, defined since
\(E\in K^\times U_P^1\). Then
\[
 \frac{w_{K,n}(\pi_0\theta)}{w_{K,n}(\theta)^2}
 =\frac{\psi_{K,n}(\Tr_{P/K}T)}{\lambda_0(E)}
  \theta\left(\frac{N_{P/K}E}{u^2}\right)^{-1}.
\]
Indeed divide \eqref{eq:mix-dominant-standard} by
\(w_K(\theta)^2\), taking \(A_\theta=\varpi^{-n}E\) and
\(C_\theta=\varpi^{-n}u\). The two Tate refinements cancel,
and the trace left over is
\(\psi_{K,n}(\Tr_{P/K}T)\). The factor
\(\omega_{\pi_0}(\varpi)^n\) from \(A_\theta\) cancels under
the change to \(\psi_{K,n}\). This uses only the ordinary
restrictions in that calculation, including at \(n=d\) in
period two.

Here take \(n=m,\ y=\beta_0,\ \theta=\mu\eta^\gamma\),
\(u=s-A^\gamma\), for \(\gamma=1,\sigma\).
The products of the two \(E\)'s and of the two \(u\)'s are
\(Y\) and \(g_A(s)\), respectively. The conjugate norm
quotient for \(\eta\) is \(B/g_s(A)^2\) and the two phases
give \(\psi_F(2\Tr_{D/F}\beta_0)\). Returning from
\(\psi_{K,m}\) to \(\psi_K\) supplies
\(\omega_0(\varpi)^m\) per ratio. The squared local dihedral-pair identity proved next fixes the reference at every even depth. Substitution gives the full unsquared quartic Rankin--Selberg factor, with Swan \(8m\) and Artin conductor \(8(m+1)\). Together with the matching calculation, this proves every same-depth test of nonscalar unramified-quadratic leading residue for this period-two family.
\end{proof}

\begin{lemma}[The squared factor of two unramified quadratic inductions]\label{calcs:C2.16}
Let \(K/F\) be unramified quadratic with involution \(\sigma\), and let \(\alpha,\beta\) be regular characters of \(K^\times\). If \(\alpha\beta\) and \(\alpha^\sigma\beta\) are ramified, then
\[
 \eps_F(s,\tau_\alpha\times\tau_\beta,\psi_F)^2
 =\eps_K(s,\alpha\beta,\psi_K)^2
  \eps_K(s,\alpha^\sigma\beta,\psi_K)^2.
\]
\end{lemma}
\begin{proof}
Put \(A=\alpha\beta\) and \(D=\alpha^\sigma\beta\).
Here \(\tau_\alpha,\tau_\beta\) correspond to the two unramified
inductions under the standard rank-two map. We apply the equal-field
case of Lemma~\ref{lem:two-dihedral}, whose local proof is independent
of the quartic comparison. Conjugation preserves \(\psi_K\) and
takes \(\alpha\beta^\sigma\) to \(D\). The two Tate Euler factors
and their duals are trivial by ramification. On the representation
side an unramified twist relating one input to the dual of the other
would make \(A\) or \(D\) unramified, by restriction to \(W_K\)
and the rank-two twist law. Thus the gamma identity is an epsilon
identity. Since \(\lambda_{K/F}^2=\omega_{K/F}(-1)=1\), squaring
gives the assertion.
\end{proof}

\begin{corollary}[The reference factor for disjoint quadratic orbits]\label{calcs:C2.17}
For two unramified quadratic inductions whose inducing characters each have Swan conductor \(m>0\) and disjoint signed leading orbits, their pair factor has Artin conductor \(4(m+1)\). The quartic parabolic reference is its square; at even \(m\) it retains the complete middle functions of both Tate factors, independently of the linearizers.
\end{corollary}
\begin{proof}
At common inducing-character Swan \(m>0\) with disjoint signed leading orbits, neither
product cancels on \(U_K^m/U_K^{m+1}\). Both have Swan \(m\).
The two Tate factors therefore give conductor \(4(m+1)\) over \(F\)
and spectral exponent zero at \(\psi_m\). The quartic parabolic
reference takes this pair twice. At \(m=2l\) its square thus retains
the complete middle functions of both Tate factors, independently
of the choice of linearizers.
\end{proof}

\subsection{Ramified tests and primitive quadratic inputs}

\begin{proposition}[Scalar factors of the period-one types]\label{calcs:C2.18}
Let \(\Pi\) be a normalized period-one type with residual representation \(\pi_0\) of depth zero or positive integral depth \(r<m\) and regular leading residue over \(k_2\). For every character \(\chi\) of \(F^\times\),
\[
 \eps_F(s,\Pi\otimes\chi,\psi_F)
 =\varepsilon_K\bigl(s,\pi_0\otimes\mu(\chi\circ N_{K/F}),\psi_K\bigr),
 \qquad a_F=4+4\max(m,\Sw_F\chi).
\]
\end{proposition}
\begin{proof}
We compare the Godement--Jacquet integrals. Put
\(k_\chi=\Sw_F\chi\), with \(k_\chi=0\) for tame or unramified
\(\chi\).
First suppose \(k_\chi\le m\). On the \(K\)-linear group twisting by \(\chi\circ\det_F\) multiplies the outer character by \((\chi\circ N_{K/F})\circ\det_K\). Write \(\mu'=\mu(\chi\circ N_{K/F})\). Its leading residue is still outside \(k\) because the added coefficient is rational. Let \(A,B_0\) be ordinary coefficients for \(\mu'\) and the residual type, taking \(B_0=0\) in depth zero, and put \(x=A+B_0\). Then \(\alpha=\overline{\varpi^m x}\in k_2\setminus k\). The field unit \(\varpi^m x\) is a \(k_2^\times\) Teichm\"uller unit times a principal field unit. The latter acts by its field character, and the central \(K\)-residue acts on the lower type by its scalar central character. The common unramified-field uniformizer has exactly the prescribed lower action.

For \(m=2j-1\), use the characteristic function of \(1+\varpi^jM_4(\OO_F)\) with the ordinary coefficient of the twisted type on this group. Its Fourier support is \(x(1+\varpi^jM_4(\OO_F))\). The additive term on this coset cancels the ordinary coefficient, and the central phase is the field value at \(x^{-1}\) times \(\psi_F(\tr_F x)\). On \(\GL_2(K)\) the same test and the same element give the lower field value and \(\psi_K(\tr_K x)\), which agree. The determinant valuations give total Swan \(4m\). Haar constants are positive and their normalized quotient is one by unitarity; arbitrary unramified parts follow by spectral shift.

For \(m=2j\), the original ordinary test has level \(j+1\) and its dual shell is \(x(1+\varpi^jM_4(\OO_F))\). Factor each middle digit into its \(K\)-linear part and its semilinear part \(B\sigma\), \(B\in M_2(k_2)\). On a pure semilinear lift the additive trace against \(x\) is zero, including the mixed product with a \(K\)-linear increment. Let \(W(B)\) denote the normalized semilinear operator on the outer Heisenberg space, of dimension \(q^4\). Its cocycle is \(\bar\psi_K(\alpha\tr(BC^\sigma))\), up to inversion of the residue character, which has order two. The coefficient \(\alpha\) here includes the determinant twist even at \(k_\chi=m\). Indeed the product of two such lifts differs from their sum by the \(K\)-linear digit \(\varpi^{2j}BC^\sigma\), where the twisted ordinary character is precisely the one with coefficient \(\alpha\). Terms of depth \(2j+1\) are invisible. Let \(T_\alpha\) be the normalized operator of the Teichm\"uller residue of \(x\), acting on \(B\) by \(\alpha/\alpha^\sigma\).

Put \(Q=\sum_B W(B)\). Using trace cyclicity and residue conjugation in the cocycle gives \(QW(C)=W((\alpha^\sigma/\alpha)C)Q\). The constant terms agree since \(N_{k_2/k}(\alpha^\sigma/\alpha)=1\). By irreducibility \(Q\) is a scalar multiple of \(T_\alpha^{-1}\). Its trace is \(q^4\) because every nonzero Heisenberg digit has trace zero. On the two diagonal one-plane factors the trace of \(T_\alpha^{-1}\) is \(-1\) each. On the off-diagonal factor the action permutes \(k_2\) by a nonidentity scalar, with only zero fixed. Thus \(\tr T_\alpha^{-1}=1\). In the dual integral \(\sum_B W(B)^{-1}=q^4T_\alpha\) cancels \(T_\alpha^{-1}\) from the field point, with positive multiplier. The remaining sum on \(M_2(k_2)\) is exactly the middle integral for the genuine lower representation \(\mu'\pi_0\) on \(\GL_2(K)\). The lower type is ordinary at level \(j\), as \(r<m\); its full field action at \(x\) is retained. This proves the assertion at the even midpoint, including \(k_\chi=m\).

Finally let \(h=k_\chi>m\) and choose an ordinary coefficient \(c\) of \(\chi\). The centre of the Fourier shell is \(x=c+H\), where \(H\) is the untwisted quartic coefficient. The quotient \(x/c\) is a principal field unit, so its action and that of the scalar \(c\) agree in the two integrals. If \(h\) is odd the test of level \((h+1)/2\) has a single ordinary coset. For \(h=2j\) both untwisted sources are already ordinary on the entire level \(j\). The trace terms from \(H\) cancel there. Expanding the determinant to degree two, each off-diagonal pair gives a split bilinear sum of positive phase. On the four diagonal entries the remaining normalized factor is \(G_F(\chi)^4\), the fourth power of the one-dimensional middle Gauss sum at \(c\). Over \(K\) it is \(G_K(\chi\circ N_{K/F})^2\) at the same coefficient. To compare, expand \(N(1+\varpi^j y)\) on the middle digit. The nonsplit residue-algebra sum is the negative of the split two-dimensional sum: together the two algebras count two roots at each trace and norm, including repeated roots, and summing the nontrivial norm character gives zero. Therefore \(G_K(\chi\circ N_{K/F})=-G_F(\chi)^2\), so the two contributions agree. The Fourier centre has valuation \(-h\), giving Swan \(4h\). Induction on the Weil side has multiplier \(\lambda_{K/F}^2=1\), finishing the scalar comparison for these normalized types.
\end{proof}

\begin{lemma}[Ramified quadratic integrals for the integral-depth types]\label{calcs:C2.19}
For the normalized period-one and period-two quartic types, the ramified quadratic test integrals admit the signed norm expressions in their compact fields. The formulas retain the full even middle coefficient and apply on both sides of the source depth.
\end{lemma}
\begin{proof}
Write \(E=F[\beta]\) for the ramified quadratic compact-type field of the test, with \(v_E(\beta)=-(2a-1)\) and character \(\Lambda_\tau\) on \(E^\times(1+\frP_E^a)\). Write \(N_{B/k}(Z+b)=\det(ZI+M_b)\), the product of
\(Z+\iota b\) over the embeddings counted with multiplicity. Set \(g_\tau(H)=N_{E/F}(H+\beta)\), \(f_H(\beta)=N_{P/F}(\beta+H)\). Write \(\Lambda_\Pi\) for the scalar action at the indicated quartic field elements, \(q=|k_F|\), and \(w(\cdot)=\varepsilon(1/2,\cdot,\psi_F)\). The two compact formulas are
\begin{equation*}
\fitmath{.987\linewidth}{\begin{aligned}
 a\le m:\quad
 \frac{w(\Pi\times\tau)}{w(\Pi)^2}
 &=\frac{\psi_F(4\,\Tr_{E/F}\beta)}
 {\Lambda_\Pi(g_\tau(H)/H^2)\,\Lambda_\tau(f_H(\beta))},\\
 a>m:\quad
 w(\Pi\times\tau)
 &=\frac{\psi_F(2\,\Tr_{P/F}H+4\,\Tr_{E/F}\beta)}
 {\Lambda_\Pi(g_\tau(H))\,\Lambda_\tau(f_H(\beta))}.
\end{aligned}}
\end{equation*}
In conductor-ideal \(\pp_F\) normalization the spectral multipliers of the absolute factors are \(q^{8m(1/2-s)}\) and \(q^{4(2a-1)(1/2-s)}\), respectively. For the first ratio the multiplier is one. The two powers of \(2\) in the phase are integral coefficients in \(F\). In particular reducing the signed trace calculation modulo the residue field before applying \(\psi_F\) loses information.

\proofstep{1}{The quartic Whittaker vector}\hypertarget{proofstep:2857642}{}  Put \(Z=\varpi^mH\), \(R=\OO_F[Z]\), \(b=\lfloor m/2\rfloor+1\). The cyclic-basis vector has \(W(1)=1\), right ordinary character \(k\mapsto\psi_F(\tr(H(k-I)))\) on \(1+\varpi^b\mathrm{End}_{\OO_F}(R)\), and its projected coefficient retains the scalar of every required field unit in \(1+\varpi R\). Here and below the ordinary trace is expressed in the basis in use. To see existence, write \(Z=s+\varpi^D c\) where \(s\in\OO_K\) has nonscalar residue. For period one \(D=m-r,\ 0\le r<m\) with residual regular coefficient \(c\) in the unramified quartic field. For period two \(D=m-d,\ c\) is a ramified uniformizer after scaling the residual coefficient. Writing \(s^\sigma\) for its other \(K/F\)-conjugate, we have \(Y=(Z-s)(Z-s^\sigma)/\varpi^D=c(s-s^\sigma+\varpi^D c)\). For period one \(Y\) gives the second unramified residue generator. For period two \(Y\) is a uniformizer, \(s-s^\sigma\) is a unit even over a dyadic base, and Hensel lifting the residue field in \(R\) gives \(R=\OO_K+\varpi^D\OO_Kc\). We use the compact basis \((1,Z,Y,ZY)\) before the cyclic rescaling.

For positive period-one residual depth, write \(A_i=1+\varpi^i\mathrm{End}_{\OO_F}(\OO_L)\), \(B_i=A_i\cap\GL_2(K)\), \(s_r=\lfloor r/2\rfloor+1\). The simple character group is \(U_L^1 B_{s_r}A_b\). On its intersection with the upper unipotent, fixing \(1\) absorbs the field unit into the deeper factors. In the split \(K\)-basis the semilinear component has depth \(b\) and zero trace. Each compact upper diagonal block has direction \(E_{12}\), whose nonzero residue is never \(k_K\)-linear; hence its \(K\)-linear diagonal entries have depth \(b\). The upper-right and lower-left depths are at least \(s_r\) and \(s_r+D\), with the latter bound coming from the change of basis \(1+\varpi^D M_4(\OO_F)\). Thus the determinant correction has depth at least \(\min(2b,2s_r+D)>m\). The resulting trace equals the upper Whittaker character. When \(r=0\), take the generic coefficient of the actual cuspidal representation of \(\GL_2(k_K)\) on the residual upper line and use the same upper character on the semilinear part. The upper cross direction in the finite extension acts trivially on the upper-fixed line: conjugating by a diagonal residue unit with \(z-1\ne0\) forces this additive character to be trivial.

For period two use chain grades. The simple group is \(U_P^1(1+\frP_B^d)(1+\frP^{m+1})\), with \(B=\mathrm{End}_K(P)\). The split-basis change has grade \(2D+1\). The semilinear component lies in grade \(m+1\), and the \(K\)-linear diagonal entry valuations are at least \(\lceil(m+1)/2\rceil\). The two off-diagonal bounds \(\lceil(d+2D)/2\rceil,\ \lceil(d+1)/2\rceil\) sum to \(m+1\). This gives the same ordinary trace identity. In both periods the resulting upper weight occurs in the finite Heisenberg representation by isotropy and nondegeneracy of its commutator form on the quotient by its radical. We use the weight and a dual functional pairing to one, then pass to the cyclic basis by multiplying the last two basis elements by \(\varpi^D\). Upper/lower elimination in the ordinary congruence group gives the asserted vector. Multiplication by an element of \(1+\varpi R\) preserves this lattice, commutes with \(Z\), acts scalarly in the true type, and preserves the ordinary projection. At an even depth it also preserves the additional upper projection modulo the next congruence group.

\proofstep{2}{Upper test \(a>m\)}\hypertarget{proofstep:2861175}{} Suppose \(a>m\).  Set \(\phi_i(y)=\psi_F(\varpi^{-i}y), A=\varpi^aH,\ X=-\varpi^a\beta,\ g=\mathrm{char}(X)=T^2+pT+n,\ f=\mathrm{char}(A)\). Divide \(f=g^2+(l_0+l_1T)g+b_0+b_1T\); then \(l_1=-\Tr\,A-2p,\ p=\varpi^a\Tr\,\beta\). In the basis \((1,A,Y',AY')\) with \(Y'=g(A)/\varpi\), put \(B=f(X)/\varpi^2\) and \(C=M_{-B}\), where \(M\) denotes multiplication. The signed companion calculation in
the half-integral chart of Proposition~\ref{calcs:C1.2}
applies here. Indeed the lower-right block of \(M_{Y'}\)
has \(21\)-entry \(-l_1/\varpi\), with middle-root weight
\(\varpi\), and the upper correction in the lower diagonal
block is \(I-l_1 E_{12}\). This gives total upper character \(\phi_a(-2l_1)\) at \(P_0(C^{-1})M_{Y'}\), including the compensating quadratic upper translation; \(P_0(y)\) exchanges the two two-dimensional blocks with factor \(y\). The test endpoint \(-B\) contributes \(\omega_\tau(-1)^{-1}\), cancelling the sign \(\omega_\tau(-1)^3\) of the functional equation. Since \(v_F(n)=1\) and \(A=\varpi^{a-m}Z\), \(Y'\in(n/\varpi)(1+\varpi R)\). Thus only a proved scalar action on the actual source is used.

On the auxiliary chain take weights \((0,1)\), repeated in rank four, with \((\frP^u)_{ij}=\pp^{\lceil(u+w_j-w_i)/2\rceil}\), and use \(1+\frP^a\). The physical lower weights are \((0,h,2h-1,3h-1)\), \(h=a-m\). For \(a=m+1\) and even \(m\), a strict lower root allowing one fewer power in the chain has \(w_i=1,w_j=0\), and gains a power from these four physical weights. All lower factors therefore reach the source ordinary group. Products of two auxiliary increments contribute trace in \(\pp^{a+1}\) after multiplication by \(A\). With \(j=\lfloor a/2\rfloor,\ \ell=\lceil a/2\rceil\), the original integral forces the last-row difference into \((\pp^j,\pp^\ell)\). On \(N_2E^\times(1+\frP^a)\) this is precisely \(N_2(1+\frP^a)\), by the bottom row \((e_1,e_0-pe_1)\) of \(M_{e_0+e_1X}\). The dual lower block cuts the extra column to \(\pp^{j+1}\oplus\pp^\ell\), of self-dual volume one; the inverse first column is prescribed modulo \((\pp^\ell,\pp^j)\). Its determinant and the same norm-field support give \(N_2(1+\frP^a)C^{-1}\). Conjugating the lower block reads its trace against \(M_X\), cancelling the opposite test character. The two quotient volumes agree. Restoring the original scale, central characters and determinant gives the second displayed formula.

\proofstep{3}{Lower test \(a\le m\)}\hypertarget{proofstep:2863476}{} Now suppose \(a\le m\).  Put \(\ell=\lceil m/2\rceil,\ b=\lfloor m/2\rfloor+1\). In the preceding polynomial calculation use \(A=\varpi^mH,\ X=-\varpi^m\beta\), \(G=M_X\) in the cyclic quadratic basis, and compare with the spherical test \(1\boxplus1\) realized with the nilpotent companion \(G_*=J_2\). The two test polynomials are congruent to \(T^2\) modulo \(\varpi\). Thus \(g(A)/A^2\in1+\varpi R\). Moreover \(\bar f\) is the square of the nonscalar leading quadratic, so \(C_i=-f(G_i)\) is the same scalar unit modulo \(\varpi\) for both tests, including at \(2\). This preserves the upper projection in the test. In each rank project to \((N\cap K_\ell)K_b\), with \(K_j=1+\varpi^jM_n(\OO_F)\). The ordinary last-row and determinant comparisons give \(N_2K_\ell\); when \(b=\ell+1\) the upper commutator reads \(\tr(J_2[E_{12},D])=D_{22}-D_{11}\). The last row of \(D\) is zero, hence the remaining diagonal digit vanishes. The ordinary integral is the same positive \(K_b\) quotient volume for the two tests. The dual column is \(\pp^\ell\OO_F^2\), and the dual quadratic support is \(N_2K_\ell C_i^{-1}\).

Here is the even middle comparison on that common domain. Let \(P_i\) be change to grouping by \(g_i(A)\), \(R_i=M_{g_i(A)}\) in that grouping, \(U_i=P_0(C_i^{-1})R_i\), and \(t_i=P_i U_i^{-1}\diag(I,k)U_iP_i^{-1}\) for \(k\in K_\ell\). The two \(P_i,U_i\) have the same reduction. Therefore \(t_*^{-1}t_i\in K_{\ell+1}\) and the ordinary law compares the two source values at \(t_iA^{-2}\) by exactly \(\phi_m(\tr((G_i-G_*)(k-I)))\): the lower right block of \(U_iP_i^{-1}AP_iU_i^{-1}\) is \(G_i\) and the discarded product has depth \(2\ell+1>m\). Conjugating by the scalar endpoint \(g_i(A)/A^2\) changes no such ordinary phase. The true quadratic vector on \(k=ul\), with upper/lower factors, has opposite trace and a correction \(\tr(G_i(u-I)(l-I))\); this correction is identical for the two tests since \(G_i\equiv G_*\pmod\varpi\). The same comparison holds under the upper averaging projector. The raw lower factor is ordinary even at \(a=m\), by the change of basis \(\diag(1,\varpi^{m-a})\) from the ramified chain. Hence the middle values cancel pointwise in the comparison, with their possible zeros, and the dual quotient and the column measure are identical. The difference of the two upper phases is \(\psi_F(4\Tr_{E/F}\beta)\). Multiplicativity for the spherical test gives the first formula. This argument keeps the whole even middle coefficient and never assigns a scalar to \(H^2\) there.
\end{proof}

\begin{proposition}[Arithmetic comparison of the ramified test formulas]\label{calcs:C2.20}
For the period-one and period-two quartic types, the signed norm formulas for ramified quadratic tests agree with the corresponding Weil factors. The comparison uses the rank-two field characters and includes the central and unramified induction signs.
\end{proposition}
\begin{proof}
\proofstep{1}{Period-one comparison over the quartic field}\hypertarget{proofstep:2866479}{} Assume the quartic type has period one.
Write the parameter as \(\Ind_{W_L}^{W_F}\Gamma\) with
\(\Gamma=\theta(\mu\circ N_{L/K})\) as in the matching comparison.
Only on \(F^\times(1+\varpi R)\) do we need the identification
\(\Lambda_\Pi(z)=(-1)^{v_L(z)}\Gamma(z)\).
Indeed the principal action is that of Step~1 of
Lemma~\ref{calcs:C2.19} and the central character contains the
determinant of the unramified four-cycle. In either period
\[
 \frac{g_\tau(H)}{H^2}\in1+\varpi^{m-a+1}R\quad(a\le m),
 \qquad
 \frac{g_\tau(H)}{N_{E/F}\beta}\in1+\varpi^{a-m}R\quad(a>m).
\]
Here \(Z=\varpi^mH\in R^\times\),
\(v_F(\Tr_{E/F}\beta)\ge1-a\) and \(v_F(N_{E/F}\beta)=1-2a\).
In particular both adjacent cases give membership in \(1+\varpi R\), without truncating the character there.

Restrict \(T\) to the unramified quartic field \(L\). Its fractional break keeps it irreducible, since unramified
restriction preserves the break and a line has integral break.
Proposition~\ref{prop:tamelabel} realizes its representation \(\tau_L\) with coefficient \(\beta\) on \(E_L=EL\) and field character \(\Lambda_L(z)=(-1)^{3v_{E_L}(z)}\Lambda_\tau(N_{E_L/E}z)\). Here the sign is the determinant of a four-cycle on the
unramified embeddings. In \(a\le m\) compare the standard Godement--Jacquet integral of \(\Gamma\tau_L\) with that of \(\Gamma(1\boxplus1)\) on the spherical line.
The latter gives the square of the standard factor of \(\Gamma\)
by multiplicativity. We use the quadratic ramified chain over \(L\), frequency \(H+\beta\) or \(H\), and Schwartz functions supported on \(1+\frP^{m+1}\) with inverse ordinary character. On this group the determinant is ordinary for \(\Gamma\) since
the trace has order at least \(\lceil(m+1)/2\rceil\) and the
determinant of the increment has order at least \(m+1\).
The original integrals have the same volume. Their Fourier cosets are \((H+\beta)(1+\frP^m)\) and \(H(1+\frP^m)\) because both multipliers have chain valuation \(-2m\). On \(Z\in\frP^m\) the test has its ordinary trace law (\(m\ge a\)); it cancels the extra \(\tr(\beta Z)\) in the Fourier phase. The full middle function left in both integrals is \(\Gamma(\det(1+Z))^{-1}\psi_L(H\,\tr Z)\). The quotient is \(\psi_L(\Tr_{E_L/L}\beta)\Gamma(g_\tau(H)/H^2)^{-1}\Lambda_L(H+\beta)^{-1}\). The valuation of \(H+\beta\) is even; its norm to \(E\) is \(f_H(\beta)\). Local epsilon induction and the rank-one comparison for \(\Pi\) give exactly the first compact formula.

If \(a>m\), use the ordinary chain group \(1+\frP^a\) in the standard integral of \(\Gamma\tau_L\). For its increment \(Z\), \(\tr Z\in\pp_L^{\lceil a/2\rceil}\) and \(\det Z\in\pp_L^a\), with \(a>m\). Therefore \(\Gamma(\det(1+Z))=\psi_L(H\,\tr Z)\); the full frequency \(H+\beta\) has valuation \(-(2a-1)\). The single coset gives \(\psi_L(\Tr_{E_L/L}(H+\beta))\Lambda_L(H+\beta)^{-1}\Gamma(g_\tau(H))^{-1}\). The unramified signs in \(\Lambda_L(H+\beta)\) and in the period-one identification of \(\Gamma\) with \(\Lambda_\Pi\) are both negative, because \(v_L(g_\tau(H))=-(2a-1)\). The induction constant \(\lambda_{L/F}^2=1\). This gives the second compact formula. Both calculations retain the actual character of the auxiliary type at its full field argument.

\proofstep{2}{Period-two reduction to an equal-rank integral}\hypertarget{proofstep:2868751}{} Now assume the quartic type has period two.  Over \(K\) let \(\sigma=\pi_K(T|_{W_K})\) be the ramified quadratic test. Its coefficient is \(\beta\) on \(E_K=EK\), and Proposition~\ref{prop:tamelabel} now gives the sign
\((-1)^{v_{E_K}(z)}\) on \(z\in E_K^\times\) from the
transposition of the two embeddings. In both ranges the relevant norm endpoint in \(E_K\) is \(N_{P/K}(\beta+H)\). Its valuation is \(-4m\) if \(a\le m\), and \(-2(2a-1)\) otherwise, hence this sign is one. Set \(B=N_{P/K}(\beta+H)\), taking the polynomial norm
over \(K\) before evaluating in \(E_K\). Then
\(N_{E_K/E}B=f_H(\beta)\) by transitivity, even when
\(E_K\simeq P\) over \(K\). On \(F^\times(1+\varpi R)\)
the action of \(\Lambda_\Pi\) agrees with \(\Lambda_{\pi_K}\)
by the principal action and the central character
(the determinant of the transposition occurs twice).
Also \(w_F(\Pi)=w_K(\pi_K)\) by Proposition~\ref{calcs:C2.6}.
We prove first, entirely on the representation side, that
\begin{equation*}
\fitmath{.987\linewidth}{\eps_F(s,\Pi\times\tau,\psi_F)
 =\eps_K(s,\pi_K\times\sigma,\psi_K).}
\end{equation*}
For the lower equal-rank calculation let \(A\) be the companion of \(\varpi^mH,\ f(T)=T^2+uT+v\), \(G\) the opposite test companion, \(g(T)=T^2+pT+n\), and \(G_*=J_2\) the reference. Put \(L_0=p-u,\ M_0=n-v,\ R=g(A)=M_0+L_0 A,\ C=-f(G)=M_0+L_0 G\). Here \(M_0\) is a unit and \(L_0\in\pp_K\), since both \(u\) and \(p\) reduce to zero. The identity \(R n(-L_0)=C\) for \(n(z)=I+zE_{12}\) follows in the two companion coordinates.

Here the first companion need not be a basis of the maximal
order. We give the projection and support details over \(K\).
Put \(\ell=\lceil m/2\rceil,\ b=m+1-\ell\),
\(K_i=1+\varpi^i M_2(\OO_K)\), and project both vectors on
\((N_2\cap K_\ell)K_b\) with the upper characters and ordinary
frequencies \(A,-G\) for \(\phi_m\) over \(K\).
For the first vector the change to the physical basis
\(1,\varpi^d\beta_0\) is
\(\diag(1,\varpi^{m-d})n(\varpi^m C_\mu)\), taking
\(H=C_\mu+\beta_0\). For the second the weight is
\(\diag(1,\varpi^{m-a})\). After the integral shear,
factor an increment at level \(b\) as upper times lower
triangular. The weighted lower increments have chain grades
at least \(2b\), hence at least \(d,a\), respectively.
The determinant twist is ordinary since \(2b>m\).
Evaluating the upper factor on the left gives exactly the
required trace on \(K_b\), so projection preserves value one.
The units \(R,C\) commute with the respective frequencies
and reduce to scalars. They preserve the projections, since
the change of an upper digit has depth at least \(\ell+1\),
zero linear trace and product error of depth \(2\ell+1>m\).
Their actions are the true field scalars before projection.
For the spherical comparison use \(G_*\) with the scaled
spherical vector, on which the corresponding scalar unit
times lower integral unipotent acts trivially.

We use the Schwartz function on \(e_2+\pp^b\OO_K^2\) with character \(\phi_m(-M_0 x_1-L_0 x_2)\) at \(e_2+x\). Its positive Fourier transform forces the inverse first column to be \((M_0,L_0)^t\) modulo \(\varpi^\ell\). To see the determinant cutoff, write \(v'=y^{-1}e_1\),
\(\Delta=\det y\), \(v'{}^\perp=(-v'_2,v'_1)\).
The opposite test gives
\(\phi_m(t(1-\Delta v'{}^\perp Gv'))=1\)
when \(t\Delta v'v'{}^\perp\in\pp_K^b M_2(\OO_K)\).
Directly \(\Delta v'\equiv e_1\bmod\pp_K^b\) by the row
box, so \(t\in\Delta\pp_K^b\) gives \(\Delta\equiv1\)
modulo \(\pp_K^\ell\). Dually \(v'\equiv Ce_1\) modulo
\(\pp_K^\ell\), so \(t\in\Delta^{-1}\pp_K^b\) gives
\(\Delta^{-1}\equiv\det C=\det R\) at that precision, by
commutation with \(G\). These congruences give \(N_2K_\ell\)
and \(N_2K_\ell R^{-1}\) by upper elimination. Directly the
upper commutator at even \(m\) removes the remaining first
diagonal digit since the last row digit is zero. On \(K_b\)
the two traces cancel the Schwartz character by \(A-G\),
giving the same positive quotient volume as for \(G_*\).
Write the dual variable \(kR^{-1}\) modulo \(N_2\), \(k\in K_\ell\). Upper translation on the test and the Fourier phase give \(\phi_m(2L_0+(L_0,M_0-L_0u)(k+k^{-1}-2I)e_1)\) after the ordinary terms have been removed. This follows from \(A-n(-L_0)G n(L_0)=\left(\begin{smallmatrix}L_0&M_0-L_0u\\0&0\end{smallmatrix}\right)\). The row in the last term is unchanged modulo \(\varpi\) for the nilpotent reference, and \(k+k^{-1}-2I\) has depth \(2\ell\). Indeed the first vector is evaluated at the same \(k\)
after extracting \(R^{-1}\). For the second use
\(n(L_0)k n(-L_0)\), unchanged modulo level \(\ell+1\).
On an upper times lower factorization at level \(\ell\)
the weighted lower part still has grade at least \(2\ell\ge a\).
After removing the linear trace, the product correction only
uses the residue \(G\bmod\varpi=J_2\) and the first digit.
This remains true termwise in the upper projection, as products
with level \(b\) are invisible. Hence the full middle functions
agree, including their zeros. The difference of the phases is \(\psi_K(2\Tr_{E_K/K}\beta)\). Indeed \(L_0-L_{0,*}=\varpi^m\Tr_{E_K/K}\beta\).
The two endpoints give \(R/R_*=g_\tau(H)/H^2\) and
\(C=-\varpi^{2m}B\) in their respective fields.
The test central sign cancels the minus in \(C\), and changing
from \(\phi_m\) to \(\psi_K\) cancels the test central power
\(\omega_\sigma(\varpi)^{-2m}\) in the quotient.
Thus
\[
 \frac{w_K(\pi_K\times\sigma)}{w_K(\pi_K)^2}=
 \frac{\psi_K(2\Tr_{E_K/K}\beta)}
 {\Lambda_{\pi_K}(g_\tau(H)/H^2)\,\Lambda_\sigma(B)}.
\]
The multiplier in the quotient is one since the endpoint
determinants are units in the scaled calculation.

For the upper equal-rank calculation move \(\mu\) to the test by the determinant twist law. Its coefficient becomes \(x=\beta+C_\mu\), with the same odd valuation as \(\beta\); let \(y\) be the coefficient of the lower representation \(\pi_0\). In general, for two ramified types of unequal half-integral breaks with dominant coefficient \(x\in D_x\) and lower coefficient \(y\in D_y\), the equal-rank answer is
\begin{equation*}
\fitmath{.987\linewidth}{w_k(\pi_x\times\pi_y)=
 \frac{\psi_k(2\,\Tr_{D_x/k}x+2\,\Tr_{D_y/k}y)}
 {\Lambda_x(N_{D_y/k}(x+y))\,\Lambda_y(N_{D_x/k}(y+x))}.}
\end{equation*}
To check the preceding formula, let the base field have residue cardinality \(q_0\), let \(2a-1>2b-1\) be the two odd Swans, and put \(X=\varpi^a x,\ Z=-\varpi^a y\). For \(i=X,Z\) write \(g_i(T)=T^2+p_iT+n_i,\ G_i=\left(\begin{smallmatrix}0&-n_i\\1&-p_i\end{smallmatrix}\right)\). Then \(v(p_X)\ge1,\ v(n_X)=1,\ v(p_Z)\ge a-b+1,\ v(n_Z)=2(a-b)+1\). Set \(l=p_Z-p_X,\ M=n_Z-n_X\), with \(l\in\pp,\ v(M)=1\). The multipliers \(e=M+lX=g_Z(X),\ e'=M+lZ=-g_X(Z)\) each have field valuation two. For \(P_1=MI+lG_X,\ P_2=MI+lG_Z,\ \rho=(l,M-lp_X)\) direct multiplication gives
\(P_1 n(-l)=P_2,\quad G_X-n(-l)G_Z n(l)=e_1\rho,\quad e_2^tP_1=\rho\).

Write \(j=\lfloor a/2\rfloor,\ \ell=\lceil a/2\rceil,\ J_a=1+\frP^a\) with the quadratic chain weights \((0,1)\). The four entry ideals of \(\frP^a\) in row order have exponents \(\ell,j+1,j,\ell\). The dominant Whittaker vector is supported on \(N D_x^\times J_a\), with its full field character. The opposite vector is expressed in \((1,Z)\) by the weight \(\diag(1,\varpi^{a-b})\). On \(k\in J_a\) the two ordinary exponents are \(+\tr(G_X(k-I))\) and \(-\tr(G_Z(k-I))\) under \(\phi_a=\psi_k(\varpi^{-a}\cdot)\); in an upper/lower factorization the weighted lower factor is in the original ordinary group, and the product error belongs to \(\tr(\frP^{2a+1})\subset\pp^{a+1}\). We use \(\Phi(e_2^t+v)=\mathbf1_{\pp^j\oplus\pp^\ell}(v)\phi_a(-Mv_1-lv_2)\). Its positive Fourier transform is \(q_0\phi_a(w_2)\) on \((M,l)^t+(\pp^{\ell+1}\oplus\pp^{j+1})^t\) and zero elsewhere. On the original support the bottom row of a multiplication matrix for \(d_0+d_1X\) forces \((d_1,d_0-p_Xd_1-1)\) into the row box; equivalently \(d_0+d_1X\in1+\pp_{D_x}^a\). The two ordinary exponents cancel \(\Phi\). The original integral is \(\vol((N\cap J_a)\backslash J_a)\).

For \(h=w_2g^{-t}\) the Fourier variable is \((h^{-1}e_1)^t\). Its box is \(e+\pp_{D_x}^{a+2}=e(1+\pp_{D_x}^{a})\), preserved by \(J_a\). The dual support is \(N J_a P_1^{-1}\); its quotient has precisely the same measure. Writing \(h=kP_1^{-1}=n(-l)[n(l)kn(-l)]P_2^{-1}\), the ordinary, Fourier and upper phases add to
\(2l+\rho(k+k^{-1}-2I)e_1\). The correction vanishes since \(k+k^{-1}-2I=(k-I)^2k^{-1}\in\varpi^a\mathfrak A\) and both entries of \(\rho\) belong to \(\pp\). This verifies the last grade also when \(a\) is even. Since \(v(\det P_1)=2\), the Fourier volume and determinant give \(q_0^{2s-1}\). The central sign cancels the minus in \(e'=-g_X(Z)\). The elements \(e,-e'\) are \(\varpi^{2a}N_{D_y/k}(x+y)\), \(\varpi^{2a}N_{D_x/k}(x+y)\). Restoring \(\psi_k\) cancels their central powers and gives the centred formula above times \(q_0^{2(2a-1)(1/2-s)}\). For \(x=\beta+C_\mu,\ H=y+C_\mu\), the determinant twist
is ordinary on \(1+\frP^a\) by \(a>m\), even at \(a=m+1\).
The new field label is \(\Lambda_\sigma(\mu\circ N_{E_K/K})\).
The norm arguments are \(B\) and \(g_\tau(H)\), with
\[
 N_{E_K/K}B=N_{P/K}g_\tau(H)
   =\det\nolimits_K(M_\beta\otimes I+I\otimes M_H).
\]
Thus the \(\mu\)-factor transfers to \(\Lambda_{\pi_K}\).
The trace of the same operator gives
\(2\Tr_{E_K/K}\beta+2\Tr_{P/K}H\). Taking the trace to \(F\)
and using \(q_K=q^2\) gives both the phase and the spectral
power of Lemma~\ref{calcs:C2.19}. This proves the compact identity.
Lemma~\ref{calcs:C2.21} below supplies the independent rank-two
comparison. Induction of the resulting four-dimensional tensor
has constant \(\lambda_{K/F}^4=1\), proving the proposition.
\end{proof}

\begin{lemma}[Primitive quadratic inputs in the ramified comparison]\label{calcs:C2.21}
Let \(\pi_K=\mu\pi_0\) as in Proposition~\ref{calcs:C2.7}
and let \(\sigma\) have parameter \(T|_{W_K}\) of odd Swan \(2a-1\).
The signed pair comparison over \(K\) holds for these two inputs,
including when either quadratic parameter is primitive.
\end{lemma}
\begin{proof}
\proofstep{1}{Rank-two descent and the boundary cases}\hypertarget{proofstep:2875176}{}
The two minimal depths are \(d-\tfrac12\) and \(a-\tfrac12\).
Indeed a scalar twist has integral depth and cannot lower a
positive half-integral break. The removed scalar has height \(m\).
For \(a\le m\) this is strictly above both minima, including
\(a=d=m\). For \(a>m\) one has
\(d-\tfrac12\le m-\tfrac12<m<a-\tfrac12\), including \(a=m+1\).
These are respectively the scalar and unequal-minimum cases
of Proposition~\ref{calc:303b} over \(K\). Its proof uses the
rank-two compact formulas of Proposition~\ref{calcs:A2.6},
the odd descent of Lemma~\ref{calcs:A2.7}, standard rank-two
lifting and the signed dihedral comparison. In particular the
integral-depth vector used there is the rank-two construction
in Lemma~\ref{calcs:D1.1}. None of these inputs uses the
quartic arithmetic comparison.

In either case the largest break belongs to just one actual
input. Hence the tensor has Swan \(4\max(m,a-\tfrac12)\)
and trivial Euler factors. The compact inputs have unequal
depth, excluding an unramified dual twist as well.
\end{proof}

\subsection{Unramified tests and the division into cases}

\begin{lemma}[Unramified quadratic tests of unequal depth]\label{calcs:C2.22}
For either normalized integral-depth quartic type, an unramified quadratic test of depth different from the source depth has the full arithmetic local factor. The two conjugate norm endpoints determine its field values and additive phase, with all unramified induction constants accounted for.
\end{lemma}
\begin{proof}
Suppose first the test parameter is \(\Ind_{K/F}\eta\), with \(\eta\) regular. Write \(h=\Sw_K\eta\), \(n=\max(m,h)\), \(A=\varpi^nH,\ X=-\varpi^n C_\eta,\ \Phi(T)=N_{P/F}(T-A),\ g(T)=N_{K/F}(T-X)\), and \(w_n(\cdot)=\varepsilon_F(1/2,\cdot,\psi_F(\varpi^{-n}\cdot))\). For depth zero take an integral cyclic generator as \(X_0\)
for the finite type and \(X=\varpi^n X_0\). More generally if
\(\eta=\eta_0(\chi\circ N_{K/F})\) with \(\eta_0\) minimal of
depth \(h_0<h\), use \(X=-\varpi^n C_\chi+\varpi^{n-h_0}X_0\),
where \(X_0\) is the signed scaled frequency of \(\eta_0\)
or the integral generator at depth zero. This is an ordinary
coefficient in the stated scaling and keeps the companion
basis cyclic even when the top frequency is scalar.
For either period of the quadratic-leading source,
\begin{equation*}
\fitmath{.987\linewidth}{\begin{aligned}
h<m:\quad \frac{w_m(\Pi\times\tau_\eta)}{w_m(\Pi)^2}
 &=\Lambda_\Pi(A^2/g(A))\,\eta(\Phi(X))^{-1}
   \psi_F(-4\varpi^{-m}\Tr_{K/F}X),\\
h>m:\quad \frac{w_h(\Pi\times\tau_\eta)}{w_h(\tau_\eta)^4}
 &=\Lambda_\Pi(g(A))^{-1}\,\eta(\Phi(X)/X^4)^{-1}
   \psi_F(2\varpi^{-h}\Tr_{P/F}A).
\end{aligned}}
\end{equation*}
Each unscaled tensor has Swan \(8\max(m,h)\), and both
Euler factors are one. For \(h<m\) use \(G=M_X\) in the
weighted basis of the genuine quadratic type and \(G_*=J_2\).
Put \(\ell=\lceil m/2\rceil,\ b=\lfloor m/2\rfloor+1\).
Since \(G\equiv G_*\bmod\varpi\), Step~3 of
Lemma~\ref{calcs:C2.19} gives the same quartic comparison.
For the test write \(X=x+\varpi^{m-h_0}X_0\), with \(x=0\)
in the minimal case. The upper shear by \(x\in\pp_F\)
is trivial on reduction. After this shear and upper/lower
factorization at level \(\ell\), weighting the lower
triangle leaves its diagonals at level \(\ell\) and raises
its lower entry by \(m-h_0\). Hence its action is ordinary
by \(2\ell>h\), including the determinant twist.
At \(h_0=0\) use a finite cuspidal vector with the opposite
upper character for \(\psi_F\) on the residue field.
The weighted lower triangle is then trivial on the finite
factor. The upper term gives the opposite character at
\(\psi_F(\varpi^{-m}\,\cdot)\).
Thus projection at \(b\) and on the upper subgroup at
\(\ell\) keeps value one. The product correction at \(2\ell\)
uses only \(\bar G\) and the digit after the shear, so
agrees with the reference. Since \(\bar\Phi\) is a quadratic
square, \(\Phi(G)\) reduces to a scalar and preserves the
upper projection. Its value is \(\eta(\Phi(X))\) since
\(\Phi(X)\in\Phi(0)U_K^1\) and the rectifier is unramified.
For the spherical test start with character of conductor
ideal \(\OO_F\) and weight by \(\diag(1,\varpi^{m+1})\).
The reference endpoint in its original basis is then
\(\Phi(0)I+\varpi^{m+1}\Phi'(0)J_2\), an integral unit
acting trivially. This proves the first compact formula.

For \(h>m\) keep the quadratic test fixed and compare the source to the spherical \(1\boxplus1\boxplus1\boxplus1\) in its cyclic nilpotent basis. Use first the vector of Step~1 of Lemma~\ref{calcs:C2.19}
on \(R=\OO_F[\varpi^m H]\). Passing from its cyclic basis
to powers is an integral upper unitriangular change.
Weight those powers by
\(\diag(1,\varpi^{h-m},\varpi^{2(h-m)},\varpi^{3(h-m)})\).
With \(\ell=\lceil h/2\rceil\ge\lfloor m/2\rfloor+1\),
the entire lower triangle at level \(\ell\) now reaches
the ordinary subgroup on \(R\), even when \(R\) is
nonmaximal. Use successive weight \(h+1\) on the spherical
reference as in Step~8 of Proposition~\ref{calcs:C1.2}. The two quartic companions have the same residue, so their upper/lower product corrections at depth \(2\ell\) agree. The field multipliers satisfy \(g(A)\in N_{K/F}(X)(1+\varpi R)\) and \(\Phi(X)/X^4\in1+\varpi\OO_F[X]\). The former acts on the raw quartic vector before applying the projection. To see the latter action in a nonmaximal order, use the
test projection of Step 8 in the proof of
Proposition~\ref{calcs:C1.2}. Only the quadratic vector
is used there, independently of the source parity.
Write
\(X=x+\varpi^{h-h_0}X_0\), using \(x=0\) when \(h=h_0\).
After the upper shear, the lower triangular factor at
\(b=\lfloor h/2\rfloor+1\) has diagonal increments
of depth \(b\) and lower entry of depth \(b+h-h_0\)
in the minimal basis. These are ordinary there, including
the inflated finite case, and the determinant error has
order \(2b>h\). Evaluate the upper part by genericity
before projecting. For \(Z_1=\Phi(G)G^{-4}\) we have
\(Z_1\equiv I\bmod\varpi\) and \([Z_1,G]=0\).
It is a principal field unit on the raw vector. For
\(k\in K_\ell\) put \(D=Z_1kZ_1^{-1}-k\). Then
\[
 v(D)\ge\ell+1,\qquad \tr(GD)=0,\qquad
 v(\tr(GDk^{-1}))\ge2\ell+1>h .
\]
Thus its character survives the projection and its
commutator with the middle digit has trivial ordinary
value. Only this relative field operator is required.
For the original domain the last-row cut and comparison of \(I+uE_{12}\) with \(I+u\det(y)(y^{-1}e_1)(y^{-1}e_1)^\perp\) force \(N_2K_\ell\). At an even depth the upper commutator removes its last diagonal digit. For the dual domain, with \(B_i=\Phi_i(G)\), the inverse first column is \(-B_ie_1\bmod\varpi^\ell\). Its quadratic expression \(v^\perp Gv\) is \(\det B_i\bmod\varpi^\ell\). Hence the domain is \(N_2K_\ell(-B_i)^{-1}\) with a common quotient measure. Transport to this fixed domain leaves the quadratic coefficient intact and gives the signed phase \(2\,\Tr A\).

For the arithmetic calculation use the lower formula
proved at the end of Lemma~\ref{calcs:C2.15} in both
periods, at \(\psi_{K,n}\). The scalar comparison needed
with it is the following. If \(\xi\) has depth \(n\)
and \(\xi'\) has smaller depth, write \(v,v'\) for their
ordinary coefficients multiplied by \(\varpi^n\). Then
\[
 \frac{w_{K,n}(\xi\xi')}{w_{K,n}(\xi)}
 =\psi_{K,n}(v')\,\xi((v+v')/v)^{-1}\xi'(v+v')^{-1}.
\]
Indeed compare the two Tate shells with centres \(v+v'\)
and \(v\). On \(1+\pp_K^{\lceil n/2\rceil}\) the inverse
of \(\xi'\) cancels the extra linear phase, so the full
middle sum is common, including at even \(n\).

Write \(S=\varpi^n C_\mu,\ T=\varpi^n y,\ A=S+T\),
\(X_\gamma=X^\gamma,\ \eta_\gamma=\eta^\gamma\) for
\(\gamma=1,\sigma\), and \(N=N_{P/K}\).
The dominant coefficient for \(\mu\eta_\gamma\) after
scaling is \(S-X_\gamma\). For \(h<m\) divide the lower
factor by \(w_{K,n}(\pi_0\mu)\) and apply the scalar formula
with \((v,v')=(S,-X_\gamma)\). For \(h>m\) divide by
\(w_{K,n}(\eta_\gamma)^2\) and use \((-X_\gamma,S)\).
The resulting ratios are respectively
\[
\begin{aligned}
 &\psi_{K,n}(-2X_\gamma)\,
  \lambda_0((A-X_\gamma)/A)^{-1}
  \mu\bigl(N((A-X_\gamma)/A)\bigr)^{-1}
  \eta_\gamma\bigl(N(A-X_\gamma)\bigr)^{-1},\\
 &\psi_{K,n}(\Tr_{P/K} A)\,
  \lambda_0(A-X_\gamma)^{-1}
  \mu\bigl(N(A-X_\gamma)\bigr)^{-1}
  \eta_\gamma\bigl(N(A-X_\gamma)/X_\gamma^2\bigr)^{-1}.
\end{aligned}
\]
The products use
\((A-X)(A-X^\sigma)=g(A)\) and
\(N(A-X)N(A-X^\sigma)^\sigma=\Phi(X)\).
The combined field arguments are in \(F^\times U_P^1\),
where \(\lambda_0\cdot(\mu\circ N)\) gives the stipulated
quartic scalar. Since \(\psi_K=\psi_F\circ\Tr_{K/F}\),
the phases over \(F\) are precisely the two in the statement.
Mackey gives these products, with only even powers of the
unramified quadratic induction constant. Both lower twists
have break \(n\), yielding the asserted conductor.
\end{proof}

\begin{lemma}[Disjoint quadratic residues for period-one types]\label{calcs:C2.23}
For a normalized period-one quartic source of depth \(m\) and residual depth \(0\le r<m\), every same-depth unramified quadratic test with disjoint nonscalar leading orbit has the full signed arithmetic local factor. The comparison uses the residual extension, including the tame residual case.
\end{lemma}
\begin{proof}
Suppose \(h=m\), the nonscalar leading orbits of the source and \(X\) are disjoint, and \(P=L\) is the unramified quartic field. Write \(A=t+\varpi^{m-r}c,\ t=\varpi^m C_\xi\in K\), \(0\le r<m\), and \(\Gamma=\lambda(\xi\circ N_{L/K})\), where \(\lambda\) is the residual Weil label, including the regular tame case. Put \(\rho=g(A),\ B=\Phi_A(X)\), and let \(g_t(Z)=N_{K/F}(Z-t)\), \(\rho_0=g(t),\ B_0=g_t(X)^2\). All are units. At odd depth the full answer, in \(\psi_m=\psi_F(\varpi^{-m}\cdot)\), is \(\Gamma(\rho)^{-1}\eta(B)^{-1}\psi_m(2\Tr_{L/F}A-4\Tr_{K/F}X)\). The ordinary group already reaches the full middle digit. The endpoint has residue in \(k_K^\times\) which acts through the central character in the residual type. The dual shell is the translate by \(-M_B^{-1}\); the minus is cancelled by the functional equation. The two arithmetic Tate sums have the same single ordinary shell. Both Euler factors are one and the Swan conductor is \(8m\).

At even \(m=2j\) the precise comparison is
\begin{equation*}
\fitmath{.987\linewidth}{\frac{w_m(\Pi\times\tau_\eta)}
 {w_m(\tau_\xi\times\tau_\eta)^2}
 =\frac{\xi(\rho_0)^2}{\Gamma(\rho)}
   \frac{\eta(B_0)}{\eta(B)}
   \psi_m(2\Tr_{L/F}A-4\Tr_{K/F}t).}
\end{equation*}
\proofstep{1}{One comparison for both periods}\hypertarget{proofstep:2882489}{}  We apply the middle calculation of Lemma~\ref{calcs:C2.15}.
Its source, test and field endpoint are now \(M=A,\ X\)
and \(Y=g(M)=\rho\), respectively. Put \(s=t\) and
\(D_0=m-r\) in period one, \(D_0=m-d\) in period two.
Write \(Z=M-s\) and \(R=\OO_K+\OO_K Z\). For \(r=0\) choose an auxiliary primitive integral \(c\) as in the matching proof. In both cases \(Z^2\in\varpi R\) since \(\Tr_{P/K}Z,N_{P/K}Z\) have positive valuation, even at \(D_0=0\) for the ramified field. Thus \(R/\varpi R=k_2[\epsilon]/(\epsilon^2)\) with \(\epsilon=\overline{g_s(M)}\) and \(\bar M=\bar s+\epsilon/(\bar s-\bar s^\sigma)\). Work in this cyclic order, not in the reduction of the full maximal order. The rank-four reference is the lower parabolic induction of the two identical toral rank-two types with coefficient \(s\), with cyclic element \(M_*=s+E_*/(s-s^\sigma)\), \(E_*^2=0\).

Here are the specific checks for using that middle module. In \(1,s,\epsilon,s\epsilon\) with the indicated integral lift, the lower increment at level \(j=m/2\) gains \(D_0\) in period one, and has physical grade at least \(2j+2D_0+1\) in period two. Hence it is ordinary. Divide by its full linear trace phase, which may be nontrivial in the field. For \(M_*\) the corresponding upper-right coefficient is zero, so the lower increment has trivial phase. On the diagonal factors the lower type in period one is ordinary since \(2j>r\), including the finite type. Corrections in passing to \(1,M,g_s(M),Mg_s(M)\) preserve the block-lower subgroup modulo \(\varpi\) with unchanged diagonal, because the basis change is lower block unipotent there. Their linear traces are retained by the full trace normalization. On the reference the lower unipotent lies in the inducing parabolic and acts trivially at the identity section. Averaging that section over the ordinary level with the inverse trace gives a nonzero Whittaker value, as the cross block at that level has ordinary phase equal to its simple-root phase. In both realizations projection intertwines the block-lower operators and is nonzero on the tensor of the two upper vectors. The same finite induced module of dimension \(q^6\) and the same one-dimensional upper weight therefore result. The field unit acts on the initial space by the two normalized torus operators
for \(g(s)\), times the indicated field scalar. In the type
\(Y/g(s)\) is principal in the maximal order. In the reference
\(g(M_*)/g(s)=1+g'(s)E_*/((s-s^\sigma)g(s))\) is lower unipotent. Commutation with the full companion makes their actions agree after normalization on every translate. This proves the equality of middle coefficients on the translated cells used below, including the test digit and column. At odd \(m\) the projected ordinary calculation of Lemma~\ref{calcs:C2.14} applies with the same order and with gain \(D_0\ge1\) for the lower block in period one. Alternatively the test representation's unit support and the last-row and first-column congruences force the two ordinary cells immediately by the multiplication-row and multiplication-column isomorphisms.

On the arithmetic side use the lower ratio of
Lemma~\ref{calcs:C2.15} with \(n=m,\ T=A-t\) and
\(u=t-X^\gamma\) for \(\xi\eta^\gamma\).
The unit \(E=A-X^\gamma\) has residue in \(k_2^\times\),
so its lower scalar is \(\lambda(E)\).
Multiplication gives \(\rho,\rho_0\) and the conjugate
norm ratio \(B/B_0\), with phase
\(\psi_m(2\Tr_{L/F}A-4\Tr_{K/F}t)\).
The two reference factors retain their complete middle
functions. The reference induction of \(\xi\circ N_{L/K}\) is the sum of \(\Ind_{K/F}\xi\) and its twist by an unramified quartic character of \(F^\times\). The twist has no effect at \(\psi_m\), since the disjoint pair has spectral exponent zero there. The signed local dihedral calculation suffices at both parities and for both periods.

\proofstep{2}{Unequal depths with nonscalar quadratic residue}\hypertarget{proofstep:2886083}{} We now consider unequal depths and a nonscalar quadratic leading residue.  Here and in the scalar-leading continuation the needed data are the actual projected coefficient and field actions described above. The smaller integral companion, in the powers of the scaled generator, reduces to the regular nilpotent in its own dimension. This comparison uses only the characteristic polynomial of the smaller operator modulo the maximal ideal. The ramified test of depth \(a-\tfrac12\) with \(a=m\) has the same nilpotent reduction, although its physical weight difference is zero. Its strict lower entry at \(\ell=\lceil m/2\rceil\) has chain grade \(2\ell+1\ge a\). For an integral smaller depth \(h<m\) the same entry gains \(m-h\), so reaches the ordinary subgroup even at residual depth zero. In the other order the strict lower entries of the smaller integral source gain at least \(h-m\) at integral test depth \(h\). At half-integral depth \(a-\tfrac12>m\) successive gains are \(a-m,a-m-1,a-m\). The zero gain possible in the middle is on an entry of auxiliary grade requiring \(\lceil(a+1)/2\rceil\) powers, sufficient even for period two. Thus the elimination is justified at adjacent depths too.

In the integral comparison at depth \(n\) the first variation on identifying the two companion domains is the difference of the two trace pairings, by cyclicity and polynomial division. All quadratic terms use only the reductions, since \(2\lceil n/2\rceil+1>n\). In particular the middle coefficient is transported before integration, including on its zero set. This gives the comparison with the spherical representation of the smaller rank by the same quotient volumes. The endpoint reduction on the quadratic test space is scalar in the smaller-test calculation since \(\bar\Phi=\bar f_2^2\) with \(f_2\) the quadratic leading polynomial, hence \(\bar\Phi(J_2)=\bar\Phi(0)I\). In the smaller-source calculation retain the quadratic coefficient and compare at \(\Phi(X)/X^4\equiv1\), even for a nonsemisimple invertible residue of \(X\). The phase comes from \(-2l_1=2\Tr A+4p\), subtracting the term of the unchanged representation in a ratio. This explains the opposite signs if one writes \(X=-\varpi^n\beta\). For period one the scalar calculation in the proof of Proposition~\ref{calcs:C2.18} uses the same extension. The two diagonal actions give product \(+1\) and the off-diagonal action fixes just zero. The split and nonsplit middle sums at a higher scalar have opposite signs before squaring. None of these arguments uses a choice of square root of a pair factor.
\end{proof}

\begin{proposition}[Scalar-leading tests and the realized correspondence]\label{calcs:C2.24}
The scalar and quadratic comparisons for the normalized integral-depth families extend to scalar-leading quadratic tests. On the realized sets of compact types and Weil parameters they define a correspondence with a unique inverse. This assertion is restricted to those families and does not classify the remaining quartic types or parameters.
\end{proposition}
\begin{proof}
If \(\tau=\chi\tau_0\) with twist-minimal \(\tau_0\), move \(\chi\) onto \(\Pi\) whenever \(\Sw\chi\le m\). Write \(\chi_K=\chi\circ N_{K/F}\), and let \(C_\chi\)
be an ordinary coefficient, zero for a tame twist. Replacing
\(\mu\) by \(\mu\chi_K\) adds \(C_\chi\) to the coefficient
without changing its leading degree or the residual data.
On every linear subgroup the determinant twist is exactly
\(\chi_K\circ\det_K\). On \(1+P^{m+1}\) in period two it
has coefficient \(C_\chi\), since the term of degree \(i\)
in the determinant has valuation at least
\(\lceil i(m+1)/2\rceil\) by the chain weights.
The distinguished weight is multiplied by the same linear
twist on the residue units. The sign is preserved as well:
the new matching test \((\mu\chi_K)^{-1}\) transfers to
\(\mu^{-1}\) by determinant twisting and both factors in
Proposition~\ref{calcs:C2.7} are unchanged. Its uniqueness
therefore identifies the twisted type before using any
scalar-leading comparison.

In period one the ordinary level gives the same assertion
by \(2(\lfloor m/2\rfloor+1)>m\). At \(m=2l\) there is
also a scalar on the semilinear digit. For an integral
\(K\)-matrix \(B\), extension of scalars gives
\[
 \det_F(1+\varpi^l B\sigma)
 =\det_K(I-\varpi^{2l}BB^\sigma).
\]
Thus twisting the normalized digit multiplies it by
\(\bar\psi_F(-c\tr(\bar B\bar B^\sigma))\),
\(c=\overline{\varpi^m C_\chi}\in k\).
Its polarization changes the cocycle coefficient from
\(s_0\) to \(s_0+c\) in Proposition~\ref{calcs:C2.11}.
This scalar is invariant under
\(B\mapsto gB(g^\sigma)^{-1}\), so the normalized residue
operators still implement the action with determinant one.
Their uniqueness follows from the odd scalar subgroup and
the perfect special linear group as in
Lemma~\ref{calcs:C2.12}. This verifies the transport also
at equality of the two depths.

If \(\chi\) is deeper than \(m\) but does not dominate \(\tau_0\), the test of half-integral depth is still a minimal ramified type; an unramified-quadratic parameter is still induced from the same unramified field and is treated by the integral-depth formulas. For a scalar-leading test of depth \(h>m\) dominating its residual test, an unramified-quadratic test uses the same higher formula as before. Write \(X=x+\varpi^{h-h_0}X_0\); the shear \(I+xE_{12}\) and weight \(\diag(1,\varpi^{h-h_0})\) transport the genuine residual vector, and the determinant twist gives precisely the ordinary trace for \(M_X\). The principal-unit endpoint and the inverse-column check only use this trace and its field scalar.

For a scalar-leading test \(\tau=\chi\tau_0\) whose minimal part has ramified compact field \(E/F\) and break \(a_0-\tfrac12<h=\Sw\chi\), let \(z=C_\chi+\beta_0\) and \(\Lambda_c=\Lambda_{\tau_0}(\chi\circ N_{E/F})\). For \(h>m\) the full signed result in the original conductor-ideal \(\pp_F\) normalization is
\begin{equation*}
\fitmath{.987\linewidth}{\frac{w_F(\Pi\times\tau)}{w_F(\tau)^4}
 =\frac{\psi_F(2\Tr_{P/F}H)}
 {\Lambda_\Pi(N_{E/F}(H+z))\,
  \Lambda_c(N_{P/F}(z+H)/z^4)}.}
\end{equation*}
Use the higher integral-depth comparison in the proof of
Lemma~\ref{calcs:C2.22}, now with the ramified residual
basis \((1,-\varpi^{a_0}\beta_0)\). For the ordinary
projection at \(b=\lfloor h/2\rfloor+1\) the two diagonal
increments have depth at least \(b\ge\lceil a_0/2\rceil\)
and the lower one has depth at least
\(b+h-a_0\ge\lfloor a_0/2\rfloor\).
These are the thresholds of \(1+\frP_E^{a_0}\), also at
\(h=a_0\). The upper factor is again evaluated on the
left. The relative endpoint commutator estimate there
uses only the integral companion and its centralizer. In the cyclic coordinates \(X=-\varpi^h z\) its reduction has a scalar eigenvalue and its companion is a two-by-two Jordan block. Its fourth power is scalar modulo \(\varpi\). The quartic polynomial ratio lies in \(1+\varpi\OO_F[X]\), and the original quartic vector supplies the scalar action at \(g(A)\) before weighting. The two negative quadratic endpoints and the JPSS signs cancel in the ratio. Undoing \(\psi_h\) introduces \(\omega_\Pi(\varpi)^{2h}\), cancelling the contribution of \(\varpi^{2h}\) in the scaled quadratic norm polynomial.

For period two, over \(K\) move \(\mu\) to the large test and set \(u=C_\mu,\ B=z+u,\ y=H-u,\ Q=N_{P/K}(B+y)\). Write \(D=EK\). The odd core remains irreducible on
restriction by Proposition~\ref{prop:tamelabel}. Its depth
\(a_0-\tfrac12\) and the depth of \(\pi_0\) are both
strictly below \(h\), since the latter is less than \(m\).
The scalar \(\mu(\chi\circ N_{K/F})\) still has height
\(h\). Hence Proposition~\ref{calcs:A2.8} identifies the
quadratic pair over \(K\), including equal core depths.
Use the compact integral of Steps 1 and 3 of the proof of
Proposition~\ref{calcs:A2.6} with the scalar on the test.
This computation requires only dominance over both cores,
independently of which core carries the scalar during descent.
With \(g_z(H)=N_{D/K}(B+y)\), the factor relative to
\(w_K(\mu(\tau|_K))^2\) is
\[
 \frac{\psi_K(2\Tr_{P/K}y)}
 {\Lambda_{c,K}(Q/B^2)\,
   \mu(N_{D/K}(Q/B^2))\,\Lambda_0(g_z(H))}.
\]
Here \(\Lambda_0\) denotes the field label of \(\pi_0\).
The standard correction is
\(\displaystyle w_K(\mu(\tau|_K))/w_K(\tau|_K)=\psi_K(2u)\Lambda_{c,K}(B/z)^{-1}\mu(N_{EK/K}B)^{-1}\).
To check this, use the ordinary Schwartz functions on \(1+\frP^{h+1}\). Their Fourier shells are \(B(1+\frP^h)\) and \(z(1+\frP^h)\). For \(Y\in\frP^h\) the residual law cancels its linear term on each shell, while \(\mu(\det(1+Y))=\psi_K(u\,\tr Y)\), since \(v_K(\det Y)\ge h>m\). The two remaining scalar middle functions agree pointwise. The trace has order at least \(\lceil h/2\rceil>m/2\).
Squaring the standard correction and multiplying the lower
formula gives the test value \(\Lambda_{c,K}(Q/z^2)^{-1}\)
and the source value
\(\Lambda_0(g_z(H))^{-1}\mu(N_{D/K}Q)^{-1}\). The unit \(Q/z^2\) has norm \(N_{P/F}(z+H)/z^4\) and has trivial unramified sign. The equality \(N_{EK/K}Q=N_{P/K}(g_z(H))\) of iterated norms supplies the source field character, also for split tensor algebras. The additive phase is \(2\Tr_{P/K}y+4u=2\Tr_{P/K}H\), and the reference is \(w_F(\tau)^4\).
Indeed, for \(J/F\) unramified of degree \(i=2,4\), induction
expresses \(w_J(\tau|_J)\lambda_{J/F}^2\) as the product
of the \(i\) unramified twists of the standard factor.
The multiplier is \(\big((-1)^{i-1}\big)^{2h}=1\)
and \(\lambda_{J/F}^2=1\).

In period one apply the same standard correction over \(L\)
with \((\mu,u)\) replaced by \((\Gamma,H)\). This gives
\[
 \frac{w_L(\Gamma(\tau|_L))}{w_L(\tau|_L)}
 =\frac{\psi_L(2H)}
 {\Lambda_{c,L}(1+H/z)\,\Gamma(N_{EL/L}(z+H))}.
\]
Here \(v_L(N_{EL/L}(z+H))=-2h\) and this norm divided
by \(N_{E/F}z\) lies in \(1+\varpi^{h-m}R\), by expansion
in \(H\). Thus the source value equals the required quartic
scalar. The other argument is a principal unit of norm
\(N_{P/F}(z+H)/z^4\) to \(E\), so its lifting sign is one.
The change of additive field contributes \(\lambda_{L/F}^2=1\)
in the numerator as well. In both periods the ratio has
spectral exponent zero, since the breaks \(m<h\) are distinct
and the compact comparison is on the same determinant shell.

For the explicitly constructed normalized pairs, these computations, the earlier matching identities, and the scalar tests give every supercuspidal test of ranks one and two. A determinant twist of any depth on the quartic representation transfers in full to the test, and the same rule holds for its proposed Weil parameter. Principal-series and special tests of rank two follow from the local multiplicativity formulas (for a supercuspidal quartic source their lower-rank Euler factors are one). Jacquet--Liu therefore determines at most one quartic generic representation with the given determinant and these factors for each specified \(V\). An assertion that all quartic parameters or all quartic types occur requires its own exhaustion argument. See \cite[\S3]{JPSS} and \cite[Theorem~1.3]{JL}.

\proofstep{1}{Recovery of the parameter in both periods}\hypertarget{proofstep:2893797}{}  In period one use the extraction below when the leading residue has degree two. In period two conjugate two presentations of a given normalized extended type. The complements isomorphic to \(k_K^\times\) are conjugate by its pro-\(2\) radical, so \(K\) and \(J\cap\GL_2(K)\) agree up to Frobenius and this conjugacy. The scalar on the principal subgroup and the distinguished compact residue character recover the extracted representation on the compact part (the unique torus weight of the larger multiplicity in the even case). The central value at \(\varpi_F\) leaves at most an unramified sign on an element of odd determinant valuation in \(\GL_2(K)\). The matching test \(\eta=\mu^{-1}\) has constituent Swans \(r_0,2m\); an unramified sign changes its epsilon by \((-1)^{r_0+2m}=-1\). Its observed phase fixes this sign. The extraction in the detailed matching calculation works in reverse on the stipulated aligned data. Thus the normalized families have a correspondence on their realized sets of types and Weil parameters, and its inverse there is unique. This argument leaves the classification and comparisons for other types and parameters as separate issues. See \cite[Theorem~2.3]{BH05} for the compact admissible-pair parametrization recalled in the second item of \S\ref{sec:inputs}, and \cite{BK} for conjugacy of maximal simple types.
\end{proof}

\begin{proposition}[The dyadic sectors with four or two unramified self-twists]\label{calcs:C2.25}
For every finite extension \(F/\mathbf Q_2\), there is a local bijection preserving central characters and all rank-one and rank-two gamma factors in each of the following sectors: quartic objects with four unramified self-twists; and quartic objects with two unramified self-twists and positive integral twist-minimal depth. The remaining twist-minimal depths in the second sector are positive half-integers.
\end{proposition}
\begin{proof}
Write \(t\) for the order of the group of unramified self-twists, computed independently on the two sides. The twist-minimal depth is the minimum depth among twists by characters of \(F^\times\).

\proofstep{1}{Unramified self-twists of order four}\hypertarget{proofstep:2896385}{} Let \(F\subset K\subset L\) be the unramified tower of degrees two and four over \(F\).
By Propositions~\ref{prop:inertia} and~\ref{prop:unramified-candidate-bijection},
the two sets for \(t=4\) are parametrized by regular characters of \(L^\times\)
up to Frobenius. In the essentially tame compact parametrization one tensors the
Heisenberg extension of \(2\)-primary determinant, trivial at the chosen
ground uniformizer, with the tame representation carrying the full
finite cuspidal label and the uniformizer value
\cite[Theorem~2.3, Proposition~2.4 and Appendix~A]{BH05}.
The permutation sign of the four-cycle contributes \(-1\) at \(\varpi\).
It remains to identify the extension in the integrals and to check
which leading residues occur.

\proofstep{2}{Inverse for a quadratic leading residue}\hypertarget{proofstep:2897715}{} Suppose the leading residue has degree two.  One can avoid a compatibility assertion between an abstract admissible-pair parametrization and the specific extension in the integral. We use the local maximal simple type theorem, including conjugacy of extended types, and the compact rank-two classification. Let the twist-minimal integral depth be \(m>0\). The defining field of the period-one type is unramified and contains \(K\). If it equals \(K\) the residual factor is the finite cusp of \(\GL_2(k_2)\). Otherwise it is \(L\) and the nearest \(K\)-coefficient leaves a difference of valuation \(-r<0\) with normalized digit outside \(k_2\). Indeed an integral difference would let every integral \(K\)-linear operator commute modulo the order, violating the negative critical exponent. The linear and semilinear commutators then give the groups in the period-one construction. After choosing the approximant character, simple-character recursion on the centralizer gives the rank-two ordinary character with this difference as coefficient. The extensions constructed there exhaust the possibilities. For positive \(r\) their Heisenberg restrictions are irreducible and the remaining quotient consists of the cyclic residue torus and the common uniformizer. Every twist on this quotient occurs by varying the lower field label. At \(r=0\) tensor the fixed outer extension with the full cuspidal factor on the residue quotient and prescribe the central uniformizer.

For uniqueness, a conjugacy of the inducing types identifies the lattice up to homothety. Indeed the compact group contains a lift of \(k_4^\times\) acting irreducibly modulo \(\varpi\), so any other stable lattice scaled into this one with nonzero reduction equals it. At level \(m\) the trace pairing identifies the same leading coefficient on that lattice modulo \(\varpi\). In the reduction of the compact inducing group its generated \(k_2^\times\) is central, both in the torus and in the full \(\GL_2(k_2)\) case. Its lifts are conjugate by the pro-\(2\) kernel, by coprime complement conjugacy. Thus we can identify \(K\), up to Frobenius, and the same centralizer subgroup \(J_K=J\cap\GL_2(K)\).

On this subgroup the character of the extended type is the character of the lower inducing representation including the twist by \(\mu\circ\det_K\), multiplied by the trace of the normalized outer residue action (one for odd \(m\)). This last trace is never zero. For even \(m\), the operators of the pure semilinear digits form a basis of the endomorphism algebra of the outer factor. Conjugation by a \(K\)-linear integral unit \(g\) permutes that basis by \(B\mapsto\bar g B(\bar g^\sigma)^{-1}\) with no coefficient, since the higher semilinear terms have zero trace. Thus the squared absolute trace counts the fixed digits, including zero. Remove central powers of \(\varpi\) first. The outer action is the same for both presentations, by its cocycle at the common leading digit and the determinant normalization proved in the matching calculation. Pointwise division on \(J_K\) now recovers the lower representation by compact character theory modulo its specified centre. Compact induction over \(K\) and the local rank-two inverse recover the same parameter up to Frobenius. This proves independence of the approximant and finite label without varying the test or assuming a quartic correspondence. The same argument accommodates an \(F\)-scalar twist of height at most \(m\). On semilinear digits such a twist changes the cocycle by its rational leading digit but leaves the normalized action of the residue group after division by the \(K\)-determinant twist, by determinant uniqueness. Twists of larger depth are restored after minimization.

For \(d\ge1\) and \(D=F\) or \(K\), the norm \(N_{L/D}\) on \(U_L^d/U_L^{d+1}\) is the residue trace. The trace pairing on the finite separable residue extension is perfect even when its degree is divisible by two. A last nonzero digit with coefficient in \(k_D\) is therefore pulled back from a character of the corresponding quotient in \(D\). Extend that single-digit character to \(D^\times\) and remove its norm pullback; the Swan strictly decreases. First remove \(F\)-scalar digits. The result is tame regular, or has leading residue of degree four, or has leading residue quadratic and nonscalar. In the third case remove the \(K\)-scalar digits, collecting one \(K\)-character of the initial depth \(m\). The remaining character has positive depth \(r<m\) with leading residue outside \(k_K\), or is tame and regular over \(k_K\), since dividing by \(K\)-norm characters preserves regularity under \(\Gal(L/K)\). These are exactly the period-one hypotheses proved above. The comparisons in \S\S\ref{app:A3} and~\ref{app:C1}
cover depth zero and a regular quartic residue. Proposition~\ref{calcs:C2.24}
then restores the removed ground twists.

There is no overlap of the two positive-depth period-one cases
on the representation side. Indeed two depth-\(m\) presentations
in the same supercuspidal have intertwining characters on
\(1+\varpi^m\mathfrak A_i\) for their respective maximal orders.
To see this, translate one of the two character spaces to have
nonzero pairing with the other by irreducibility, using the
contragredient for the second space. After this translation the
two trace characters agree on the intersection. The trace dual
of an intersection of lattices is the sum of their duals, so
\[
  (H_1+\varpi^{1-m}\mathfrak A_1)
  \cap(H_2+\varpi^{1-m}\mathfrak A_2)\ne\varnothing .
\]
The characteristic polynomial of a common element scaled by
\(\varpi^m\) reduces to both leading polynomials. An irreducible
quartic and the square of an irreducible quadratic are distinct.
This argument also shows that an \(F\)-scalar translation of
the leading digit preserves its degree.

\proofstep{3}{Inertia orbits of length two}\hypertarget{proofstep:2902633}{} Now assume \(t=2\).  By Proposition~\ref{prop:inertia} the parameter is
\(V=\Ind_{W_K}^{W_F}R\), where \(R|_{I_K}\) is irreducible of dimension two
and the orbit of \(R\) has size two. The rank-two dyadic classification expresses \(R=\mu S\) with \(S\) twist-minimal, totally ramified and of odd Swan \(r_0\). If the minimum over \(F\)-scalar twists is integral \(m\), the \(K\)-scalar \(\mu\) is dominant. Its digit lies in \(k_K\setminus k_F\), since an \(F\)-scalar norm twist removes a digit in \(k_F\) and would lower the depth. Thus \(r_0<2m\), exactly as required for the period-two construction. Conversely a nonscalar \(k_K\)-digit cannot be cancelled by an \(F\)-scalar twist and has integral minimum \(m\).

For a quartic supercuspidal, Proposition~\ref{prop:quartic-automorphic-self-twists} gives \(t=4/e(\mathfrak A)\). Maximality of the centralizer order gives \(e(\mathfrak A)=e(P/F)\) for the simple coefficient field. If \(t=2\) and the twist-minimal depth is integral, the stratum is \([\mathfrak A,2m,0,H]\). A scalar leading residue of \(\varpi^mH\) would be cancelled by a scalar character of Swan \(m\) on \(1+\frP^{2m}\). The determinant is ordinary on this subgroup, so the twisted vector would be fixed there, reducing the depth to at most \(m-\tfrac12\). Thus \(k_P\) contains \(k_K\), and \(e(P/F)=2,\ [P:F]\mid4\) force \(P/K\) ramified quadratic. Choose \(C\in K\) maximizing \(v_P(H-C)\). An even finite value can be improved by a term of \(K\). If the value were nonnegative, a \(K\)-linear projection with distinct actions on the two successive graded \(k_K\)-lines would commute with \(H\) modulo the order but lie outside \(\OO_P+\frP\), contrary to the negative critical exponent of a simple stratum. Hence \(v_P(H-C)=-r_0\), odd, with \(0<r_0<2m\). The simple-character recursion, intrinsic extraction and sign comparison in the period-two calculation of \S\ref{app:C2} now apply to the actual maximal type. 
Conversely, for the given \(R=\mu S\) take the odd minimal
quadratic type over \(K\) of \(S\), with field \(D\), coefficient
\(\beta_0\) of valuation \(-r_0\), and extended character
\(\lambda_0\). Choose an ordinary coefficient \(C\) for \(\mu\)
of valuation \(-m\) over \(K\), and set \(H=C+\beta_0\).
The residue of \(\varpi^m H\) generates \(k_K\), so \(F[H]\)
contains \(K\) and equals \(D\). On the \(D\)-ideal chain the
critical exponent is \(-r_0\). Indeed, on semilinear maps the
commutator with \(C\) shifts grades by \(-2m\) exactly, and the
correction by \(\beta_0\) has strictly higher grade. On the
linear part, commuting with the odd leading shift of \(\beta_0\)
in the graded algebra forces the two diagonal residues to agree.
Conversely the projection onto one basis direction over \(K\)
attains grade \(-r_0\) in the commutator and has unequal residues.

Use the groups of Proposition~\ref{calcs:C2.5}, with \(P\) now
denoting the radical of the chain order. On \(J_B^1\) prescribe
\(\lambda_0(\mu\circ\det_K)\), and on \(1+P^{m+1}\) the trace
character of \(H\). They agree on the intersection since
\(d=(r_0+1)/2\le m\) and on \(P_B^{m+1}\) the trace has depth
at least \(\lceil(m+1)/2\rceil\) and the quadratic determinant
term has depth at least \(m+1\). The first group normalizes
the second character since \([H,J_B^1]\subset P^{d-r_0}
\subset P^{-m}\), the trace annihilator bound.
These are the recursive restrictions for the approximant \(C\):
on \(1+P_B^d\) the correction to \(\mu\circ\det_K\) is precisely
the ordinary character of \(\beta_0\), and \(D^\times\)
normalizes both prescriptions. This gives the simple character.

Its Heisenberg representation extends to \(J\) directly. Normalize
an intertwiner for a generator of the residue units to have
the order of that generator as an exponent. Its commutator with
an intertwiner for a field uniformizer is scalar, of odd order
and of order dividing the dimension \(q^2\), hence trivial.
The two operators therefore give an extension since these
generators split \(D^\times/U_D^1\). A residue twist sets the
distinguished weight to the desired one. Scaling the uniformizer
operator sets the value at \(\varpi\), with two choices since
\(v_D(\varpi)=2\). Proposition~\ref{calcs:C2.7} selects exactly
one for the prescribed lower character. Thus the maximal type
realizes \(R\), including its arithmetic sign.
There are no depth-zero quartic supercuspidals with \(t=2\).
The depth of any period-two stratum lies in \(\tfrac12\mathbf Z\).
See \cite[Chapters~1, 3 and~6, especially Lemma~6.2.5]{BK}.

\proofstep{4}{Independence of the minimizing twist}
On the minimal representatives we have exhaustion on both
sides, recovery of a unique parameter from the type, and
uniqueness in the other direction by the local converse
theorem. To pass to all twists, write \((V,\Pi)\) for any
one of these pairs with common minimum \(m\), allowing
\(m=0\). The scalar comparisons and
Lemma~\ref{lem:quartic-analytic-swan-depth} give
\[
 \operatorname{depth}(\Pi\chi)
 =\tfrac14\Sw(V\chi)=\max(m,\Sw_F\chi).
\]
For the last equality use unequal breaks off the boundary
and minimality at equality. Thus two minimizing choices
differ by a character \(\chi\) of height at most \(m\).
The parameter \(V\chi\) is still minimal, and has the same
group of unramified self-twists. The representation assigned
to it on the minimal set is \(\Pi\chi\), since transferring
\(\chi\) to each test gives identical factors and the same
central character for the two candidates. The local converse
theorem applies before undoing either minimizing twist.
Injectivity on that set gives the identical assertion for
the inverse. This proves that twisting back is well defined
in both directions.
\end{proof}

\chapter{Half-integral minima in the unramified construction}\label{ch:half}

At a half-integral minimum the residue of the normalized square
determines which quadratic approximation to use. We compare the
tests closest to that approximation, then show how to recover the
inducing orbit. The last step is to check that the resulting cases
exhaust the half-integral minima.

\section{The two half-integral cases and the inverse construction}\label{app:C3}\runningguide{Part \thepart\quad\S\thesection\qquad The two half-integral cases and the inverse construction}

A rational residue permits a repeated quadratic type and a genuine quartic type. The depth of the next coefficient separates their comparisons. For the quadratic pair occurring at the repeated type see \S\ref{sec:qpair-mixed}.

\subsection{Conductors and the polynomial at the endpoint}

\begin{proposition}[Scalar comparison for a nonscalar normalized square]\label{calcs:C3.1}
Let \(P/K\) be ramified quadratic, where \(K/F\) is unramified quadratic. Suppose \(v_P(H)=-(2a-1)\) and the residue of \((\varpi^aH)^2/\varpi\) lies in \(k_K\setminus k_F\). The quartic and quadratic compact types defined by the same field character yield corresponding quartic compact and Weil candidates with the same determinant and every scalar-twisted local factor.
\end{proposition}
\begin{proof}
Assume \(P/K\) ramified quadratic, \(n=2a-1>0,\ v_P(H)=-n,\ \alpha=\varpi^aH\), and \(\overline{\alpha^2/\varpi}\in k_K\setminus k_F\). Then \(H\) is minimal over both \(F\) and \(K\): its valuation is coprime to the ramification index two, and its normalized square generates the residue extension over \(F\). The period-two chain of fractional \(P\)-ideals gives orders \(\mathfrak A\subset\mathrm{End}_F(P),\ \mathfrak B\subset\mathrm{End}_K(P)\). The basis \((1,\alpha,\alpha^2/\varpi,\alpha^3/\varpi)\) is integral: the first and third vectors give a residue basis and their multiples by the uniformizer \(\alpha\) give the next graded layer. The minimal odd stratum has one-dimensional extended type on \(P^\times(1+\frP_\mathfrak A^a)\); use any field label \(\Lambda\) agreeing on \(U_P^a\) with \(z\mapsto\psi_F(\Tr_{P/F}(H(z-1)))\). The same field character on \(P^\times(1+\frP_\mathfrak B^a)\) gives a genuine quadratic type over \(K\) by trace transitivity. Denote the two compact inductions by \(\Pi,\pi_K\), let \(S\) correspond locally to \(\pi_K\), and set \(V=\Ind_{K/F}S\). The common field character gives
\(\omega_\Pi=\det V\) since the permutation sign occurs twice.
To see irreducibility, let \(\xi\) run through tame characters
of \(K^\times\) trivial at \(\varpi\). The single-coset
calculation below over \(K\), with scalar coefficient zero,
gives
\[
 \frac{w_K(S\xi)}{w_K(S)}
 =\xi(N_{P/K}H)^{-1}
 =\bar\xi(-\bar u)^{-1},\qquad
 \bar u=\overline{\alpha^2/\varpi}.
\]
Indeed \(\Tr_{P/K}\alpha\in\pp_K\), so
\(N_{P/K}\alpha/\varpi\) reduces to \(-\bar u\).
This ratio is unchanged by an unramified twist of \(S\),
since both Swans are \(n\), but it distinguishes the two
Frobenius conjugates as \(\bar u\notin k_F\).
Also \(S\) has no nontrivial unramified self-twist by the
determinant and the odd Swan. Thus \(V\) is irreducible and
its unramified self-twists are precisely those trivial on
\(W_K\), giving \(t=2\).

For every character \(\chi\) of \(F^\times\) one has
\(\displaystyle \eps_F(s,\Pi\otimes\chi,\psi_F)=\eps_K(s,\pi_K\otimes(\chi\circ N_{K/F}),\psi_K)=\eps_F(s,V\otimes\chi,\psi_F)\).
If \(h=\Sw\chi<a\), take an ordinary coefficient \(c\) of \(\chi\) with \(v_F(c)\ge-(a-1)\), choosing \(c=0\) for tame \(\chi\). On \(1+\frP^a\) the full frequency is \(D=H+c\): the quadratic and higher determinant minors have depth at least \(a\), and the trace depth is at least \(\lceil a/2\rceil\). For the pairing attached to \(\psi_F\) the trace-dual of \(\frP^i\) is \(\frP^{1-i}\), by the two-step chain entry ideals. The Fourier support is exactly \(D+\frP^{1-a}=D(1+\frP^a)\). The centred epsilon factor is \(\psi_F(\Tr_{P/F}D)\Lambda(D)^{-1}\chi(N_{P/F}D)^{-1}\). A normalized type coefficient gives the same quotient volume after translating the single dual coset, with the usual self-dual weight (or determine its positive modulus by unitarity after unramified normalization). Over \(K\) the same computation has exactly these field-character, absolute norm and trace values. The spectral Swan is \(2n\) on \(F\).

If \(h\ge a\), choose the ordinary scalar coefficient \(c\) of valuation \(-h\). Compare the standard integral for \(\Pi\chi\) with the spherical reference for four copies of \(\chi\), using Schwartz functions on \(1+\frP^{h+1}\). The Fourier cosets are \(D(1+\frP^h)\) and \(c(1+\frP^h)\). They have the same determinant weight and \(D/c\in U_P^1\); the genuine residual character is ordinary on \(1+\frP^h\). On every increment \(Y\) there the remaining middle function is \(\chi(\det(1+Y))^{-1}\psi_F(c\,\tr Y)\) on both sides. This proves, including for even \(h\),
\begin{equation*}
\fitmath{.987\linewidth}{\frac{w_F(\Pi\chi)}{w_F(\chi)^4}
 =\Lambda(H+c)^{-1}
   \chi\!\left(N_{P/F}(H+c)/c^4\right)^{-1}
   \psi_F(\Tr_{P/F}H).}
\end{equation*}
The identical two-dimensional calculation over \(K\) gives the right side upon division by \(w_K(\chi\circ N_{K/F})^2\). Unramified quadratic epsilon induction and the unramified twisting law give \(w_K(\chi\circ N)^2=w_F(\chi)^4\); also \(\lambda_{K/F}^2=1\). The spectral Swan is \(4h\). Both Euler factors are one and the common determinant gives agreement at every additive character. The same calculation over \(K\) uses only the ordinary
coefficient and works for arbitrary scalar characters of
\(K^\times\), as required for the two conjugate tests below.
\end{proof}

\begin{lemma}[Ramified quadratic tests at half-integral depth]\label{calcs:C3.2}
For the half-integral family with nonscalar normalized square, the compact and arithmetic factors agree for every twist-minimal ramified quadratic test of break \(b-\tfrac12\), for all source and test indices \(a,b\ge1\), including \(a=b\). The equality includes the signed local constant.
\end{lemma}
\begin{proof}
Retain the half-integral datum just defined and put \(t=a-\tfrac12\). For a twist-minimal quadratic test of break \(b-\tfrac12\), coefficient \(\beta\) in its ramified type field \(E/F\), and full type character \(\Lambda_\tau\), put \(c=\max(a,b)\). For every \(a,b\ge1\), including \(a=b\), the compact and arithmetic factors agree and their common value at the level-one additive character is
\begin{equation*}
\fitmath{.987\linewidth}{\eps_F(s,\Pi\times\tau,\psi_F)
 =q^{4(2c-1)(1/2-s)}
  \frac{\psi_F(2\Tr_{P/F}H+4\Tr_{E/F}\beta)}
  {\Lambda(N_{E/F}(H+\beta))\,\Lambda_\tau(N_{P/F}(\beta+H))}.}
\end{equation*}
Set \(A=\varpi^cH,\ X=-\varpi^c\beta,\ g(T)=N_{E/F}(T-X),\ f(T)=N_{P/F}(T-A)\), and use \(Y=g(A)/\varpi,\ B=f(X)/\varpi^2,\ C=-M_B\). The same signed companion matrices in the alternating weighted basis give phase \(-2l_1\) for \(f=g^2+(l_0+l_1T)g+b_0+b_1T\). Both multipliers are integral chain units. Indeed the coefficient of \(T^{4-i}\) in \(f\) has valuation at least \(\lceil i/2\rceil\), giving integrality of \(f(M_X)/\varpi^2\) in the quadratic chain order, and the determinants are related by the norm resultant. If \(b\le a\), \(\bar Y=\bar u+\overline{N(X)/\varpi}\), \(\bar u=\overline{\alpha^2/\varpi}\notin k_F\); this remains outside \(k_F\) even for \(b=a\), and \((1,A,Y,AY)\) is an actual fractional-ideal-chain basis. If \(b>a\), the residue of \(Y\) is the nonzero \(\overline{N(X)/\varpi}\), and the powers of the original basis acquire weights \((0,b-a,2(b-a),3(b-a))\). The ordinary quartic projection in the auxiliary chain is nonzero, since every weighted strict lower root reaches the source ordinary group. The field unit \(Y\) preserves that projection. In both cases the full field character is available.

Use the two integrals of Step~4 of
Proposition~\ref{calcs:C1.2} at
\(\phi_c=\psi_F(\varpi^{-c}\,\cdot)\), with successive root
weights \(1,\varpi,1\) in rank four. Put
\(J_i=1+\frP_i^c\) in the alternating chains,
\(u=\lfloor c/2\rfloor,\ v=\lceil c/2\rceil\), and \(r=(0,1)\).
We first cut down the dual column in both orders of the depths.
In the block companion for \(A\) one has
\[
 A_{21}=\varpi e_1 r,\qquad A_{12}=\varpi C e_1 r .
\]
Indeed \(A^2=\varpi Y-pA-n\), and the component of
\(A^2Y\) in the first block is \(-(b_0+b_1 A)/\varpi\).
For the argument \(P_0(g)n_+(z r)\), translate on the right by
the lower unipotent block \(e_1 l\), with
\(l\in\pp^v\oplus\pp^{u+1}\). Its ordinary phase is trivial
by \(r e_1=0\). Conjugating to the left gives
\[
 \begin{pmatrix}I-e_1(lz)r&e_1l g^{-1}\\0&I\end{pmatrix},
\]
of upper character \(\phi_c(-lz)\). Thus
\(z\in\pp^{u+1}\oplus\pp^v\), of self-dual volume one
as \(u+1+v=c+1\). On this box \(n_+(zr)\in J_4\) has
trivial character. This reduction includes \(c=1\).

When \(b\le a\), use the compact quartic support
\(N_4 P^\times J_4\) to bound the two quadratic variables. For the direct integral \(\diag(g,I)\) fixes the last covector \(l\). If its support factorization is \(n(1+V)M_e\), then \(l(M_{e^{-1}}-I)=lV\). In this basis \(l(\pp_P^i)=\pp_F^{\lfloor i/2\rfloor}\). Applying the last identity on every ideal and choosing the parity of \(i\) forces \(v_P(e^{-1}-1)\ge a\). Thus the field is absorbed in \(J_4\) and \(g\in N_2J_2\). In the zero-column dual integral \(P_0(g)M_Y\) fixes \(1\). Writing its support factorization as \(n M_e(1+V)\) gives \(e^{-1}=(1+V)(1)\in1+\pp_P^a\). The lower-right block of \(P_0(g)M_Y=\diag(I,gC)U\), \(U\) the upper chain normalizer of the polynomial calculation, now forces \(gC\in N_2J_2\). The quadratic vector is transported from its own chain by \(\diag(1,\varpi^{a-b})\). On \(J_2\) its trace is \(-\tr(M_X(k-I))\), by upper/lower factorization and \(\tr(\frP^{2a+1})\subset\pp^{a+1}\); the translated genuine field eigenvalue is \(\Lambda_\tau(-B)\). This proof avoids assigning the unweighted support to a weighted test.

When \(b\ge a\), the test is in its actual chain basis.
Conjugating the upper block of grade \(c\) in the direct
integral pairs \(\varpi r(g-I)\) with all first columns in
\(\pp^v\oplus\pp^u\), giving \(r(g-I)\in\pp^u\oplus\pp^v\).
The bottom row of \(M_{t_0+t_1X}\) is \((t_1,t_0-pt_1)\),
so the test support reduces to \(N_2J_2\). In the dual
integral the lower block \(e_2l\) pairs
\(\varpi(g^{-1}e_1-Ce_1)\) with \(l\in\pp^u\oplus\pp^v\).
Thus \(g^{-1}e_1-Ce_1\in\pp^v\oplus\pp^u=\pp_E^c\)
and the test support gives \(N_2J_2 C^{-1}\).
In either range the remaining dual variable is \(g=k C^{-1}\)
modulo \(N_2\), with \(k\in J_2\). In
\(U=P_0(C^{-1})M_Y\) the change of the ordinary phase is read
from \(UAU^{-1}\), whose bottom diagonal block is
\(C^{-1}M_X C=M_X\). This cancels the opposite test phase.
Right translation identifies the quotient measures, and
\(\Lambda_\tau(-1)\) cancels the JPSS central sign.

For the absolute normalization put \(D=\diag(I_2,\varpi I_2)\).
Conjugating the argument by \(D\) gives the standard
Whittaker character at \(\phi_c\). It preserves the direct
argument, and
\[
 D P_0(g)n_+(zr)D^{-1}
 =\varpi^{-1}P_0(\varpi^2g)n_+(\varpi^{-1}zr).
\]
The dual weight \(|\det g|^s\) and the column measure give
\(q^{4s-2}\). The central factor is
\(\omega_\Pi(\varpi)^{-1}\omega_\tau(\varpi)^{-2}\).
Since \(Y=\varpi^{2c-1}N_{E/F}(H+\beta)\) and
\(B=\varpi^{4c-2}N_{P/F}(\beta+H)\), the total central
powers are \(-2c,-4c\), cancelled on restoring \(\psi_F\).
The spectral exponent becomes \(8c-4\) in powers of
\(q^{1/2-s}\), as claimed.

Over \(K\) compare the types of \(S\) and \(T|_{W_K}\)
using Proposition~\ref{prop:tamelabel} for the latter.
For the equal-rank calculation of
Proposition~\ref{calcs:C2.20} order the signed companions
with the larger break first. At \(a=b\) take the first
coefficient \(\alpha\) and the other \(X\).
The constant-term difference has valuation one even then,
as their normalized norm digits lie in
\(k_K\setminus k_F\) and \(k_F\), respectively.
The linear-coefficient difference has valuation at least one.
Thus the two multipliers have valuation two in their ramified
fields, giving distance two at equality. Both the unequal
cases and this equality are covered by
Proposition~\ref{calc:303b}. The lifted test argument
\(N_{P/K}(\beta+H)\) has \(EK\)-valuation \(-2(2c-1)\)
in all three cases, so the lifting sign is one.
Norm and trace transitivity, \(q_K=q^2\) and
\(\lambda_{K/F}^4=1\) give the stated quartic factor.

\proofstep{1}{Companion and projection for half-integral families}\hypertarget{proofstep:2915165}{}  With columns as above, \(J=M_X\), \(E_{12}\) the elementary matrix and \(g=T^2+pT+n\), multiplication by \(Y\) has blocks
\begin{equation*}
\fitmath{.987\linewidth}{M_Y=\begin{pmatrix}0&C(1-l_1 E_{12})\\ I&D\end{pmatrix},\qquad
 De_1=-(l_0,l_1)^t/\varpi.}
\end{equation*}
Indeed \(Y^2=-(l_0+l_1 A)Y/\varpi-(b_0+b_1 A)/\varpi^2\), and \(A^2=\varpi Y-pA-n\). Thus the middle simple root has weight \(\varpi\) and gives \(-l_1\), and the last gives another \(-l_1\). Since \(l_1=-\Tr A-2p\), the displayed numerator is the full phase even at residue characteristic two. In the high test \(b>a\), the differences between the true and auxiliary lattice grades in the weighted basis are \(0,2(b-a),4(b-a),6(b-a)\). For the rational leading square replace the last two by \(4(b-a)+b_*,6(b-a)+b_*\), with \(b_*+2\) the critical valuation of \(g_*(\alpha)\). These lists are nondecreasing, so weakly lower factors of grade \(b\) reach the actual ordinary group. The replacement of the third vector by \(Y\) and the fourth by \(AY\) is upper unipotent preserving the alternating chain. The product of two increments of grade \(b\) against \(A\) has grade at least \(2b+1\). This proves the nonzero projection by upper and weakly lower elimination. The field unit normalizes that projection by commutation. The column volume uses \(\lfloor b/2\rfloor+1+\lceil b/2\rceil=b+1\), the conductor exponent of the scaled additive character, and the same identity with \(a\) for the other scaling. The endpoint has central sign \(\omega_\tau(-1)^{-1}\), cancelling \(\omega_\tau(-1)^3\).
\end{proof}

\begin{proposition}[Integral-depth tests and the intrinsic half-integral label]\label{calcs:C3.3}
For the half-integral family with nonscalar normalized square,
the integral-depth supercuspidal quadratic tests agree with the
arithmetic factors. At fixed \(P,H\) and central character they
determine the field label up to characters trivial on
\(F^\times U_P^1\) and on \(H^2\). The scalar and equal-break
tests of Proposition~\ref{calcs:C3.1} and Lemma~\ref{calcs:C3.2}
resolve this ambiguity. The extended type determines the
quadratic type up to conjugacy and Frobenius. The construction
and inverse apply to this family. A rational normalized square
requires a separate comparison.
\end{proposition}
\begin{proof}
Let the supercuspidal quadratic test have integral depth \(h\). For an unramified-quadratic induction take its inducing character \(\eta\) over \(E=K\), with coefficient \(C\) (a primitive integral generator is allowed at level zero). For a scalar-dominant test with ramified minimal part, \(E\) is that part's compact type field and \(C=C_\chi+\beta_0\) is the full frequency. We use \(g_C(H)=\prod_{\iota:E/F}(H+\iota C)\) and \(f_H(C)=\prod_{\iota:P/F}(C+\iota H)\); \(C\) stays fixed in the latter polynomial. In the unramified inducing case \(\Lambda_\tau\) can be replaced in the following displays by \(\eta\): the argument has even valuation in the lower range and is principal in the upper range. The centred formulas are
\begin{equation*}
\fitmath{.987\linewidth}{\begin{aligned}
h<a:\quad w_F(\Pi\times\tau)
  &=\frac{\psi_F(2\Tr_{P/F}H+4\Tr_{E/F}C)}
   {\Lambda(g_C(H))\,\Lambda_\tau(f_H(C))},\\
h\ge a:\quad\frac{w_F(\Pi\times\tau)}{w_F(\tau)^4}
 &=\frac{\psi_F(2\Tr_{P/F}H)}
   {\Lambda(g_C(H))\,\Lambda_\tau(f_H(C)/C^4)} .
\end{aligned}}
\end{equation*}
For \(h<a\) first remove any dominant scalar from the test,
also in the unramified inducing case. Indeed write
\(\tau=\tau_0\chi,\ C=C_0+c\), taking a cyclic coefficient
of the minimal test (an integral residue generator at depth zero).
Transfer \(\chi\) to the source. The calculation on the ordinary
group in Proposition~\ref{calcs:C3.1} replaces \(H\) by \(H+c\)
and \(\Lambda\) by \(\Lambda(\chi\circ N_{P/F})\), with
unchanged normalized square residue. The return to the stated
formula uses
\[
 N_{P/F}g_{C_0}(H+c)=N_{E/F}f_H(C),\qquad
 2\Tr_{P/F}c=4\Tr_{E/F}c.
\]
If the remaining minimal test is ramified, its break
\(b-\tfrac12\) is below \(a-\tfrac12\). Apply
Lemma~\ref{calcs:C3.2} to this test and the translated
source, then use the two identities above. For an unramified
induction write \(h\) temporarily for the remaining integral
depth. Its scaled minimal coefficient generates the integral
order, including the chosen finite generator at depth zero.

For this minimal unramified test take \(A=\alpha,\ X=-\varpi^a C=\varpi^{a-h}X_0\). The residue of \(g_X(A)/\varpi\) is \(\bar u\notin k_F\). Thus this is again an actual quartic chain basis, and the covector and fixed-vector arguments above give the complete two supports, including the dual column of volume one. To check the weighted quadratic vector, factor \(1+Z=ul\) in its chain group of grade \(a\) and use the weight \(\diag(1,\varpi^{a-h})\). The lower factor in the unramified test reaches its ordinary group because \(\lceil a/2\rceil,\lfloor a/2\rfloor+a-h\ge\lfloor h/2\rfloor+1\). Replacing the denominator \(1+Z_{22}\) in its upper simple root by one has error of depth at least \(a+1\) in \(\psi_a\). The change in the first diagonal entry contributes zero since the signed companion has entry \(G_{11}=0\). Equivalently the product error has trace in \(\pp^{a+1}\). The field endpoint is \((f(0)/\varpi^2)(1+\varpi^{a-h}\OO_F[X_0])\): this follows coefficientwise from \(v(f_0)=2,\ v(f_1)\ge2,\ v(f_2),v(f_3)\ge1\). Its scalar action is therefore the full field value also for the tame test and in a nonmaximal test order. For an unramified inducing field the two standard factors \(w_K(S\eta),w_K(S\eta^\sigma)\) calculated by the low scalar formula above yield the stated result. The tensor Swan conductor is \(4(2a-1)\) throughout the lower range.

For \(h\ge a\) take \(A=\varpi^hH\) and compare the source
with the quartic nilpotent reference at fixed test.
For unramified induction choose the cyclic
\(X=-\varpi^h C\) as in Lemma~\ref{calcs:C2.22},
retaining the integral residue generator at residual depth
zero. In the ramified case use \(X=-\varpi^h C\) with
the full translated coefficient. The change from \((1,\alpha,\alpha^2/\varpi,\alpha^3/\varpi)\) to ordinary powers of \(A\) has diagonal entries \(1,\varpi^d,\varpi^{2d+1},\varpi^{3d+1}\), \(d=h-a\). The effective chain grades are \(i(2d+1)\). For \(k\in K_{\ell}\), \(\ell=\lceil h/2\rceil\), the physical lower Gauss factor therefore lies in the true ordinary group of grade \(a\), including at \(d=0\). In the cyclic power basis the two quartic companions have the same residue \(J_4\), so the full upper/lower product correction at even \(h\) is identical. The raw source field unit is \(g_X(A)\in N(X)U_P^1\); the test's relative field unit \(\Phi_A(X)/X^4\in1+\varpi\OO_F[X]\) preserves its projector. The common middle coefficient, negative test endpoint, JPSS sign and the two quotient volumes cancel in the fixed-test ratio exactly as in the higher integral-depth calculation above. The additive remainder is \(2\Tr_{P/F}H\). For unramified inducing field use the two higher scalar formulas for \(S\) over \(K\). For a scalar translate of a ramified minimal type of break
\(a_0-\tfrac12<h\), the quadratic projection in
Proposition~\ref{calcs:C2.24} applies without a separation
condition. Indeed its diagonal and lower bounds are
\(b_1,\ b_1+h-a_0\) for \(b_1=\lfloor h/2\rfloor+1\),
at least \(\lceil a_0/2\rceil,\lfloor a_0/2\rfloor\),
respectively. Also \(\bar\Phi_A=T^4\) even at \(h=a\),
giving the same principal relative unit.
Over \(K\) the scalar dominates both odd cores, including
\(h=a=a_0\). Apply Proposition~\ref{calcs:A2.8} and the
compact ratio in Steps~1 and~3 of the proof of
Proposition~\ref{calcs:A2.6} with this scalar on the test.
By Proposition~\ref{prop:tamelabel} the lifted test uses
the norm pullback on principal units. Its relative argument
\(N_{P/K}(C+H)/C^2\) over \(EK\) is principal and has
norm \(f_H(C)/C^4\) down to \(E\). The other argument is
\(N_{EK/K}(H+C)=g_C(H)\), with both norms taken after
scalar extension. The phase over \(K\) is
\(\psi_K(2\Tr_{P/K}H)\) and
\(w_K(\tau|_K)^2=w_F(\tau)^4\) by unramified induction.
This gives the second formula without using a quartic
comparison over \(K\). The tensor Swan conductor is \(8h\). All these unequal-rank Euler factors are one.

We specify what the integral-depth tests detect.
Fix \(P,H\) and the central character, and let \(\delta\)
be the quotient of two field labels giving the same factors
in the two displays. It is trivial on \(F^\times U_P^a\).
The tame test gives \(\delta(H^2)=1\), since
\(g_C(H)/H^2\in U_P^{2a-1}\) for integral \(C\).
Put
\[
 R=\varpi^{1-a}/H,\qquad S_1=\varpi^a H,\qquad
 Q_z(T)=1+\Tr_{K/F}(z)T+N_{K/F}(z)T^2.
\]
Both \(R,S_1\) are uniformizers of \(P\), with
\(RS_1=\varpi\) and \(\overline{S_1/R}=\bar u\).
For \(z\in\OO_K\) the two test ranges give
\[
 \delta(Q_z(R))=\delta(Q_z(S_1))=1.
\]
Indeed take \(C=\varpi^{1-a}z\) below and
\(C^{-1}=\varpi^a z\) above, dividing the two norms by
\(H^2\) and \(N_{K/F}C\), respectively. In the first case
integral \(C\) gives a principal unit already in \(U_P^a\),
and \(z=0\) is immediate. Every negative-valuation \(C\)
occurs in the scalar calculations over \(K\). Extend the
ordinary character on the deep units and prescribe a regular
tame restriction independently. More precisely, if
\(h=-v_K(C)>0\), the character
\(1+y\mapsto\psi_K(Cy)\) on
\(U_K^{\lfloor h/2\rfloor+1}\) is multiplicative and has
last nontrivial digit at \(h\). Extend it to \(U_K^1\),
and choose a residue character not fixed by Frobenius.
Evaluate the already identified arithmetic factor by the two
scalar calculations over \(K\) with coefficients \(C,C^\sigma\).
This allows arbitrary \(C\) in the two norm identities even
if the compact calculation used a different cyclic generator.

On grade \(2j+1<a\) take \(z=\varpi^j y\).
The traces of \(\bar y\) run through \(k_F\), giving
both directions \(\varpi^j R,\varpi^j S_1\), independent on
the residue space. On grade \(2j<a\), \(j\ge1\), take a
trace-zero unit \(b\in\OO_K^\times\) and compare
\(Q_{z+\varpi^{j-1}b}(R)\) with \(Q_z(R)\). Their quotient
minus one is
\[
 \frac{\varpi^{j-1}R^2}{Q_z(R)}
 \left(\Tr_{K/F}(z^\sigma b)+\varpi^{j-1}N_{K/F}b\right).
\]
The parenthesis runs through all residues, also at \(j=1\).
Since \(R^2/\varpi\) reduces to \(\bar u^{-1}\), this
direction and the ground units span the even grade.
Descending from \(U_P^a\) proves triviality on \(U_P^1\).
Conversely every integral-depth test has
\(g_C(H)\in H^2U_P^1\) below and
\(g_C(H)\in (N_{E/F}C)U_P^1\) above, including scalar
translates of ramified tests. This proves the exact ambiguity.

In particular the sign \((-1)^{v_P}\) is invisible in
these two displays. The untwisted standard factor determines
\(\Lambda(H)\) since \(v_P(H)\) is odd. To recover all
residue values, for \(z\in k_F^\times\) use the ramified
test of Lemma~\ref{calcs:C3.2} with
\(\beta^2=\varpi^{1-2a}[z]\), where \([z]\) is the
Teichm\"uller lift. This is a minimal quadratic coefficient
by Eisenstein applied to \(\varpi^a\beta\).
The field argument \(H^2-\beta^2\), multiplied by
\(\varpi^{2a-1}\), reduces to \(\bar u-z\).
Together with the lines of \(1\) and \(\bar u\), already
known, these are all \(k_F\)-lines of \(k_K\).
Finally \(H\) and \(\varpi\) generate the valuation group.
This recovers the entire label.

\proofstep{1}{Exhaustion with nonscalar square}\hypertarget{proofstep:2921451}{}  A scalar of depth \(<a\) changes \(\alpha\) by an element of \(\varpi\OO_F\) and preserves \(\bar u\). A scalar of depth \(\ge a\) gives integral depth by the preceding standard calculation. Hence these pure sources, together with all their scalar twists, are distinguished inside the order-two half-integral family. The character test and the three quadratic calculations cover every test: unramified-quadratic induction, ramified minimal half-integral depth (including subdominant scalar twists), and a dominant scalar twist of a ramified minimal test. Local multiplicativity gives the remaining generic tests, and transfers arbitrary source twists. For choice independence, a conjugacy of extended quadratic types over \(K\) identifies their \(J_B\) and characters. Its ramified-chain edge in the \(\GL_2(K)\) tree is determined by \(J_B\): a determinant-odd element interchanges its two vertices and cannot fix a second edge midpoint since the connecting segment would contain a fixed vertex. The corresponding \(F\)-chain order is therefore the same. Equality of the ordinary characters on \(1+\frP_B^a\) puts the two possible coefficients in the same coset modulo \(\frP_B^{1-a}\subset\frP_A^{1-a}\). Their quartic characters agree on \(J_B(1+\frP_A^a)\), so they give the same quartic representation. Conversely a conjugacy of the quartic types carries the residue Teichm\"uller complements in their compact parts to each other after conjugation by the pro-\(2\) radical. The field generated by such a complement is \(K\); its centralizer recovers \(J_B\) and the restricted character, up to \(\Gal(K/F)\). The residue \(\bar u\) is independent of the quadratic presentation: multiplying the coefficient difference by \(\varpi^a\) gives grade at least \(a+1\), hence its normalized square is unchanged modulo \(\pp_P\). Finally an odd-level period-two quartic stratum with nonscalar normalized square must have \(e(P/F)=2\), residue degree two and a coefficient minimal over \(F\). This is exactly the construction above. Conversely an odd
quadratic type over \(K\) with this nonscalar digit gives
the quartic type by Proposition~\ref{calcs:C3.1}.
To restore twists, two minimizing choices differ by a
character of height \(<a\) by the scalar formula. On their
common ordinary group the changes on both sides are
\(H\mapsto H+c\) and
\(\Lambda\mapsto\Lambda(\chi\circ N_{P/F})\).
The latter equality on \(P^\times\) follows directly from
the determinant, also over \(K\) by norm transitivity.
Thus the two inverse constructions commute with this change.
For a rational normalized square, the field degree, the chain basis and the polynomial-unit argument can change. In a ramified equal-depth test with the same rational digit the quantity \(n_Z-n_X\) may belong to \(\pp^2\); the unit-shell proof for disjoint digits then no longer determines the phase.
\end{proof}

\begin{lemma}[Polynomial endpoint valuations at a rational collision]\label{calcs:C3.4}
At an equal-depth rational normalized-square collision, write \(g_D(z)=z^2+p_Dz+n_D\) and \(g_E(z)=z^2+p_Ez+n_E\), and put \(l=p_E-p_D\), \(M=n_E-n_D\). If \(\alpha\) and \(X\) are the corresponding ramified uniformizers, then
\[
 v_D(g_E(\alpha))=v_{EK}(g_D(X))
 =\min\{2v_K(M),\,2v_K(l)+1\}.
\]
For \(\Phi=g_Dg_D^\sigma\), the valuation of \(\Phi(X)\) is twice this value, with both endpoints zero when \(M=l=0\).
\end{lemma}
\begin{proof}
At equal depth the change of valuation has an exact formula uniform in the conductor. Work over \(K\) with the genuine odd quadratic coefficient of the residual rank-two parameter and the quadratic test over \(F\). In the common scale let \(\alpha\) be the ramified source uniformizer in its quadratic compact field \(D/K\), and \(X\) the signed test uniformizer in the ramified field \(E/F\). Write \(g_D(z)=z^2+p_Dz+n_D,\ g_E(z)=z^2+p_Ez+n_E\) for their monic polynomials. Suppose the normalized norm digits have the same residue. Set \(l=p_E-p_D,\ M=n_E-n_D\), considered in \(K\). Then \(v_K(M)\ge2,\ v_K(l)\ge1\). With \(v(0)=+\infty\), put
\(d=\min\{\,2v_K(M),\,2v_K(l)+1\,\}.\)
The exact equalities \(g_E(\alpha)=M+l\alpha,\ -g_D(X)=M+lX\) give \(v_D(g_E(\alpha))=v_{EK}(g_D(X))=d\). When the two terms are present their valuations have opposite parity, so they cannot cancel. For \(\Phi(z)=g_D(z)g_D^\sigma(z)\), with \(\sigma\) the nontrivial automorphism of \(K/F\), one further has \(v_E(\Phi(X))=2d\) because \(X\in E\) and \(EK/E\) is unramified quadratic. If \(d<\infty\), the two multipliers \(g_E(\alpha)/\varpi\) and \(\Phi(X)/\varpi^2\) have valuations \(d-2\) and \(2(d-2)\) respectively. If \(M=l=0\) both vanish. The two rank-two factors on the unramified quadratic field admit the following calculation throughout this range. A separate quartic calculation below treats repeated ramified quadratic types.
\end{proof}

\subsection{The repeated ramified quadratic case}

\begin{proposition}[The repeated ramified quadratic construction]\label{calcs:C3.5}
Let \(T_0\) correspond to a twist-minimal quadratic supercuspidal representation of odd Swan conductor, and let \(U\) be the tame unramified quadratic induction defined by a nontrivial character of \(k_2^\times/k^\times\). Then \(T_0\otimes U\) is irreducible with two unramified self-twists. The repeated quadratic compact type has the same central character, and its tame dual-orbit test factors agree with the arithmetic factors, including their signs.
\end{proposition}
\begin{proof}
Let \(F/\mathbf Q_2\) be finite with residue field \(k\) of order \(q\), let \(K/F\) be unramified quadratic with residue field \(k_2\), and let \(\psi_F\) have conductor ideal \(\pp_F\). Start with a twist-minimal supercuspidal \(\tau_0\) of \(\GL_2(F)\), of odd Swan \(m=2a-1\), parameter \(T_0\), compact field \(E=F[H]\), \(v_E(H)=-m\), and extended type character \(\lambda\). Let \(\eta\) be a nontrivial character of \(k_2^\times/k^\times\), extended to \(K^\times\) trivially on \(\varpi\) and \(U_K^1\). It is Frobenius-regular since \(q+1\) is odd. Set \(U=\Ind_{W_K}^{W_F}\eta\) and \(V=T_0\otimes U\). The two summands of \(V|_{W_K}\) are inequivalent even on inertia. Indeed \(T_0|_{P_F}\) is irreducible and \(\eta,\eta^\sigma\) act differently on tame inertia. Thus \(V\) is irreducible with two unramified self-twists.

We use the rank-four chain \((\pp_E^i\oplus\pp_E^i)_i\) and its order \(\mathfrak A\). On \(1+\frP_{\mathfrak A}^a\) use \(\psi_F(\tr_F(H(g-1)))\), with \(H\) acting on both summands. On \(\GL_2(\OO_E)\) take \((\lambda\circ\det_E)\rho_{\eta^2}\), where \(\rho_{\eta^2}\) is the inflated finite Green cuspidal. On the centralizer scalars prescribe
\(\Lambda_4(xI_2)=(-1)^{v_E(x)}\lambda(x)^2\).
These agree on overlaps: the quadratic error of the determinant on \(1+\pp_E^a M_2(\OO_E)\) has valuation at least \(2a\), and the finite central character on \(k^\times\) is one. Compact induction of this extended maximal simple type gives \(\Pi\). Its central character is \(\omega_{\tau_0}^2=\det V\). The normalization of an arbitrary repeated type will be verified
in Proposition~\ref{calcs:C3.7}.

For every tame quasicharacter \(\nu\) of \(F^\times\), let \(\tau=\tau_0^\vee\nu,\ T=T_0^\vee\nu\) and \(\mu=\eta(\nu\circ N_{K/F})\). Put \(\Psi=\psi_F|_k\) and \(\Psi_2=\Psi\circ\Tr_{k_2/k}\), and define \(\mathcal G(\chi)=\sum_{z\in k_2^\times}\chi(z)\Psi_2(z)\). Then
\begin{equation*}
\fitmath{.987\linewidth}{\begin{aligned}
\gamma_F(s,\Pi\times\tau,\psi_F)
 &=\gamma_F(s,V\otimes T,\psi_F)\\
 &=q^{\,2m(1/2-s)}
 \nu\!\left(N_{E/F}(H)^{-2}\right)q^{-1}
 \mathcal G(\bar\mu^{-2}),\\
L(s,\Pi\times\tau)&=L(s,V\otimes T)=1,\qquad
a_F(\Pi\times\tau)=a_F(V\otimes T)=8+2m.
\end{aligned}}
\end{equation*}
The bar denotes residue restriction. In particular \(\nu=1\) gives centred root number \(+1\) for every \(a\) and every dyadic \(F\). At full coincidence the conductor decreases by \(2m\) from the disjoint leading-digit value \(8+4m\).

\proofstep{1}{Compact functional equation}\hypertarget{proofstep:2929487}{}  In the two \(E\)-lines use the \(F\)-bases \((1,H)\), \((H,H^2)\). The two within-line coefficients of the Whittaker character come from \(H\), and the middle coefficient comes from the finite upper unipotent via \(\psi_E(z)=\psi_F((M_z)_{22})\) in the basis \((1,H)\). This character induces \(\Psi\) on \(k\). Writing \(z=u+vH\), its argument is \(u+v\Tr H\), and \(v_F(\Tr H)\ge1-a\). We check compatibility on the intersection with \(N_4\).
The determinant forces translation zero. Modulo
\(\frP_{\mathfrak A}^a\) the unipotent is therefore an integral
\(E\)-matrix. Its diagonal blocks fix \(1,H\), respectively,
so both multipliers equal one modulo \(\pp_E^a\). Its lower
block is zero. Remove the integral \(E\)-upper shear and
only an ordinary unipotent remains. On this last group the
two within-line roots are read by the trace of \(H\).
The middle root is trivial since an error of grade \(a\)
sends \(H\) into \(\pp_E^{a-m}\), whose \(H\)-coordinate
lies in \(\pp_F^{\lceil a/2\rceil}\). On the removed shear
the middle root is exactly the residue character above.
Thus the standard Whittaker character agrees on the entire
intersection. We use the compactly induced Whittaker function with finite normalized Bessel function \(J_\rho\) and the genuine quadratic Whittaker function of \(\tau\), with opposite upper character.

In the ordinary \(j=0\) Rankin--Selberg integral, the quadratic support reduces the variable modulo its upper unipotent to a multiplier \(t\in E^\times\) times the ordinary group. If the quartic compact factor translates the chain by \(i\),
the fixed last covector has the same image on
\(\pp_E^j\oplus\pp_E^j\) and
\(\pp_E^{j+i}\oplus\pp_E^{j+i}\) for every \(j\).
This is possible only at \(i=0\), since a shift by two
multiplies the image by \(\varpi\). Thus
\(v_E(t)=2i=0\) by the determinant. On the residue quotient the finite factor is \(J_\rho(\diag(\bar t,1))\). Conjugation of the upper character forces \(\bar t=1\), giving \(J_\rho(1)=1\). The remaining field characters cancel on \(U_E^1\), since \(\nu\) is tame. Normalize this quotient volume to one.

In the dual \(j=1\) chart the quadratic Whittaker function again absorbs the ordinary right factor. Expressed in the common \(E\)-coordinates the matrix is \(Q=\left(\begin{smallmatrix}0&H^{-1}\\ Ht&L\end{smallmatrix}\right)\), where \(L:E\to E\) is \(F\)-linear and \(L(H)=0\). Its inverse first column is \((0,H)\). Left upper unipotents fix the first basis vector, so this column forces the lattice translation of the quartic type to be \(m\), and \(v_E(t)=2m\). Write \(t=H^{-2}z\). Removing \(H^{-1}I_2\) leaves \(\left(\begin{smallmatrix}0&1\\z&Z\end{smallmatrix}\right)\) with \(Z=L M_H\), \(Z(1)=0\). On support let \(n_2\) be the second diagonal block of
the left upper unipotent. The bottom-left block after
removing this unipotent shows that \(n_2^{-1}M_z\) is
\(E\)-linear modulo \(\frP_E^a\), the grade-\(a\) ideal
in \(\End_F(E)\). Since \(z\) is a unit, \(n_2^{-1}\)
is also such a multiplier modulo this ideal, and it fixes \(H\). If it agrees with an \(E\)-multiplier \(v\) modulo that ideal, fixing \(H\) gives \(v-1\in\pp_E^a\). Thus that unipotent lies in \(1+\frP_E^a\). Consequently \(Z\) is also \(E\)-linear modulo \(\frP_E^a\), and \(Z(1)=0\) forces \(Z\in\frP_E^a\). Conversely this condition suffices, by removing the resulting upper shear in the ordinary group. The finite multiplier left on the shell is \(\left(\begin{smallmatrix}0&1\\\bar z&0\end{smallmatrix}\right)\).

For the measure computation put \(\alpha=\varpi^aH,\ D_0=\diag(1,\varpi^{-a})\) and use the integral basis \((1,\alpha)\). In the dual chart write \(G=D_0w_2{}^tg^{-1}D_0^{-1}\) and \(u\) for the extra row. Then \(Z(\alpha)=-M_\alpha G D_0{}^tu\). Since \(Z(1)=0\), the condition is \(Z(\alpha)\in\pp_E^{a+1}\), of coordinate volume \(q^{-a}\) for the self-dual measure of \(\psi_F\). The Jacobian is \(q^{a-1}|\det G|\), giving row volume \(q^{-m}|\det G|^{-1}\). The dual determinant and this volume give \(q^{2m(1/2-s)}\). The sign \(\omega_\tau(-1)^3\) cancels \(\lambda(-1)\) from the finite-cell determinant.

The remaining finite sum is computed directly. For \(s_z=\left(\begin{smallmatrix}0&1\\ z&0\end{smallmatrix}\right)\) one has
\(\sum_{z\in k^\times}\bar\nu(z)^2 J_{\rho_{\eta^2}}(s_z)=-q^{-1}\mathcal G(\bar\mu^{-2})\).
Indeed the finite Bessel projection averages the character of \(s_z n(u)\) with \(\Psi(-u)\). Its determinant is \(z\) and its trace is \(zu\) in characteristic two. Green's formula contributes minus each of the two labels for a regular elliptic class, minus the single label for a nonscalar matrix with double root, and zero for distinct split roots. Each \(v\in k_2^\times\) therefore occurs once with \(z=Nv\) and \(u=\Tr(v^{-1})\). Inverting \(v\) gives the stated sum. The scalar factors are \(\Lambda_4(H^{-1}I_2)\lambda_\tau(H^{-2})=-\nu(N_{E/F}(H)^{-2})\), where \(m\) odd accounts for the minus. This proves the compact formula. For \(\nu=1\), sum first on the nonzero trace-zero line and then on the lines of nonzero trace. Since a nontrivial norm-one character is trivial on \(k^\times\), the Gauss sum is \(q\).

\proofstep{2}{Adjoint tame twists and the arithmetic factor}\hypertarget{proofstep:2933701}{}  Put \(A=\Ad^0T_0\). It has determinant one and no wild inertia invariants. With \(b\in k^\times\) defined by \(\Psi(z)=(-1)^{\Tr_{k/\mathbf F_2}(b z)}\), its tame twist rule is
\(w_F(A\nu)/w_F(A)=\nu([b]N_{E/F}(H)^{-1})\), and \(\Sw(A)=m\).
Here is a descent requiring the quadratic comparison only
over \(K\). By Proposition~\ref{prop:tamelabel} the restriction
of \(T_0\) has the same odd Swan and coefficient \(H\)
in \(EK\), and remains twist-minimal by its nonintegral
break. For tame \(\xi\) over \(K\), apply
Proposition~\ref{calcs:A2.4} to this quadratic type and
its dual twisted by \(\xi\). This uses the common-group
case, proved there by odd tame descent from the dihedral
calculation. By Lemma~\ref{calcs:A2.3} the product of the
two field characters is \(\xi\circ N_{EK/K}\).
Its Tate character on the additive group has conductor
ideal \(\pp_{EK}^{1-m}\). Indeed for the nontrivial
conjugation \(\iota\) over \(K\), the different is
generated by \(\alpha-\alpha^\iota
=\varpi^a(H-H^\iota)\) since \(\alpha\) is a uniformizer.
Thus the trace character divided by \(H-H^\iota\) has
conductor exponent \(2-2a\), and
\(\Tr_{EK/K}(Hz/(H-H^\iota))=z\) for \(z\in K\). The Euler factors
are those of \(\xi\), since \(A\) has no wild invariants
and \(EK/K\) is totally ramified.
Dividing out the \(\xi\)-factor and comparing with
\(\xi=1\) therefore gives
\[
 \frac{w_K(A|_{W_K}\xi)}{w_K(A|_{W_K})}
   =\xi\bigl([b]N_{E/F}(H)^{-1}\bigr).
\]
Indeed the norm of \(H\) is unchanged. For ramified
\(\xi\) the residue sum has weight \(\bar\xi^{-2}\)
in place of \(\bar\xi^{-1}\), giving \(\bar\xi(b)\)
by squaring the residue variable. For unramified \(\xi\)
the two exponents are \(m-1\) and \(-1\).

Taking \(\xi=\nu\circ N_{K/F}\), induction gives the
square of the ground twist ratio on the left. The
unramified quadratic twist has the same exponent on
\(A\nu\) and \(A\), since their inertia invariants vanish
and their Swans agree. In particular unramified variation
gives \(\Sw(A)=m\). On tame residue characters the ground
ratio is multiplicative by tame twist variation
\cite[\S4.6]{DeligneHenniart}. Their group has odd order,
so the squared identity recovers the stated ratio.

Now \(V\otimes T=(1\oplus A)\otimes U\nu\). Write \(\delta\) for the unramified quadratic character. The virtual tame representation \(U-1-\delta\) has dimension zero and trivial determinant, so \(w_F(A\otimes U\nu)=w_F(A\nu)w_F(A\nu\delta)=-\nu([b]N(H)^{-1})^2\). Here \(w(A)^2=1\) by duality and the unramified twist contributes \((-1)^m\). Unramified quadratic induction on the other summand gives \(w_F(U\nu)=-q^{-1}\mathcal G(\bar\mu^{-1})\) for the level-one \(\psi_F\). Changing variables by squaring on \(k_2\) gives \(\mathcal G(\bar\mu^{-2})=\bar\mu(b)\mathcal G(\bar\mu^{-1})=\bar\nu(b)^2\mathcal G(\bar\mu^{-1})\). All phases thus agree, \(A\otimes U\nu\) has Swan \(2m\), and \(U\nu\) has no inertia invariants by regularity. Unramified shifts give the equality for general quasicharacters. The proof uses neither global lifting nor an identification of \(E\) with a Weil inducing field of \(T_0\).

The aligned tests even recover the finite label up to Frobenius. With its restriction to \(k^\times\) prescribed, knowing the Gauss sums after all norm twists recovers the sum of the label on each norm fibre, weighted by \(\Psi_2\), by multiplicative Fourier inversion. Rescaling \(z\) by \(c\in k^\times\) gives all additive frequencies on the trace coordinate. At zero frequency the sum on a norm fibre vanishes by regularity. Additive inversion recovers the sum of the label at \(z,z^q\) for \(z\notin k\). The restriction on \(k^\times\) supplies the remaining values, and independence of distinct multiplicative characters recovers the Frobenius orbit.

\proofstep{3}{Normalization of the aligned calculation}\hypertarget{proofstep:2936452}{}
For the extra row the two self-dual ground coordinates
give \(\vol(\OO_F^2)=q\). The determinant of \(M_\alpha\)
has absolute value \(q^{-1}\), that of \(D_0\) has absolute
value \(q^a\), and \(Z(1)=0\). This gives the row volume of
Step~1. Combining it with the dual weight gives
\[
 q^{-m}|\det G|^{s-1}=q^{2m(1/2-s)}
 \qquad(v_F(\det G)=2m).
\]
There is one quotient cell of the original volume for each
\(\bar z\in k^\times\), by right translation by the field
multiplier and normalization of the ordinary group.
The sign \((-1)^m\) from the scalar \(H^{-1}I_2\)
cancels the minus from Green's formula. On the arithmetic
side the signs from induction and the odd adjoint Swan
cancel as well.
\end{proof}

\begin{lemma}[Reduction of the other tests for repeated types]\label{calcs:C3.6}
For a repeated quadratic quartic type, a quadratic test outside the tame twist orbit of the dual residual type is controlled by the squared rank-two pair factor and its conductor. Wherever the squared rank-two comparison and conductor comparison hold over the ground field, the compact and arithmetic quartic factors agree with their full signs.
\end{lemma}
\begin{proof}
There is a uniform identity entirely on the linear-group side. Let \(B\) be a quadratic supercuspidal outside the tame twist orbit of \(\tau_0^\vee\). Write \(d=f(\tau_0\times B,\psi_F)\) for the exponent of \(q^{1/2-s}\), so the rank-two pair has Artin conductor \(4+d\). Its Euler factor is one. Then
\begin{equation*}
\fitmath{.987\linewidth}{w_F(\Pi\times B)=(-1)^d w_F(\tau_0\times B)^2,\qquad
a_F(\Pi\times B)=8+2d.}
\end{equation*}
The proof also works for an irreducible unitary principal series \(B\). It yields the standard factors of \(\Pi\) under every scalar twist. For arbitrary dyadic \(F\), using this identity to compare an individual quadratic test with its Weil parameter requires the \emph{squared} rank-two pair identity over \(F\). The preceding calculation over the unramified quadratic field alone does not constitute that identity over \(F\).

\proofstep{1}{Test selection by a shear}\hypertarget{proofstep:2938751}{}  Denote by \(\frP_2\) the radical in \(\End_F(E)\) and put \(H_1=U_E^1(1+\frP_2^a)\). Keep the physical bases used above and let \(R_y=\left(\begin{smallmatrix}1&y\\0&1\end{smallmatrix}\right)\) in \(\GL_2(E)\). At \(\diag(g,I_2)\) the compact quartic Whittaker function equals the Whittaker function of \(\tau_0\) restricted to \(N_2H_1\), extended by zero. In fact the fixed last covector forces lattice translation zero. Modulo upper unipotents the finite reduction is upper triangular with last diagonal entry one, and the finite Bessel function vanishes unless the other diagonal entry is one. The surviving \(E\)-unit is consequently in \(U_E^1\). Right translation by \(R_y\) multiplies the integrand by \(\psi_F(e_2^tg[yH])\), where the column is in the \((1,H)\) basis. Thus the quartic ordinary integral has determinant degree zero and value
\(I_y=\int_{(N_2\cap H_1)\backslash H_1}\lambda(g)W_B(g)\psi_F(e_2^tg[yH])\,dg\).

If \(y\in\OO_E\), the phase is constant on \(H_1\), since \(H_1\subset1+\frP_2\) and the \(H\)-coordinate of \(\pp_E^{1-m}\) lies in \(\pp_F\). The compact average then vanishes. Indeed \(B\) could contain \(\lambda^{-1}|_{H_1}\) only in the excluded tame orbit. The isotypic space is finite-dimensional. Its \(E^\times\)-action, after division by \(\lambda^{-1}\), factors through the abelian group \(E^\times/U_E^1\) and has an eigenvector. Frobenius reciprocity and irreducibility of the extended quadratic types give an inducing character differing by a character of \(E^\times/U_E^1\). Each such character is a tame norm pullback from \(F\).

Some \(I_y\) is nonzero for a suitable \(W_B\). The characters indexed by \(y\in E\) separate the row \(e_2^tg\). On the fibre of \(e_2^t\), the intersection with the mirabolic lies in the ordinary subgroup, and \(\lambda(\left(\begin{smallmatrix}u&v\\0&1\end{smallmatrix}\right))=\psi_F(v)\). Choose a compactly supported Kirillov function on the diagonal equal to one on a small subgroup of units and zero off it. The pushforward density at \(e_2^t\) is then a positive multiple of that subgroup's volume. Local constancy and finite Fourier inversion give the assertion. Fix such a \(y\), put \(h=-v_E(y)>0\), and let \(c=H^{-1}y^{-1}\), \(v_E(c)=m+h\).

The rank-two equal-rank functional equation measures this same integer. Put \(R(t)=e_2^tM_t\) and choose the row test supported on \(R(U_E^1)\), with phase \(\psi_F(R(t)[yH])\). In the physical basis \(R(U_E^1)=e_2^t+(\pp_F^a,\pp_F)\).
Indeed \(R(t_0+t_1H)=(t_1,t_0+t_1\Tr H)\).
This box is stable under right multiplication by \(1+\frP_2^a\):
for \(t\in U_E^1\) the change in \(R(t)\) evaluates the
\(H\)-coordinate of \(tX(1)\) and \(tX(H)\),
\(X\in\frP_2^a\), of respective depths at least
\(\lceil(a+m)/2\rceil\) and \(\lceil a/2\rceil\).
The row cut on the full quadratic support is consequently
exactly \(N_2 H_1\). The direct integral is \(I_y\).
In column coordinates the Fourier support is
\[
 -yH+(\pp_F^{1-a}+\OO_F H)=-yH+\pp_E^{-m}.
\]
Every vector there has valuation \(-m-h\). On the dual
support \(g=nM_t k\), \(k\in1+\frP_2^a\), the inverse first
column is \(k^{-1}(t^{-1})\), of valuation \(-v_E(t)\).
Thus the only dual determinant degree is \(m+h\).
Since \(I_y\ne0\) and both Euler factors are one, the
functional equation forces \(d=m+h\) without a pair
correspondence.

\proofstep{2}{Finite Steinberg comparison}\hypertarget{proofstep:2941638}{}  Let \(J^0=\GL_2(\OO_E)(1+\frP_{\mathfrak A}^a)\). Form the normalized compact Whittaker function on \(N_4J^0\) using the same ordinary character and \(\lambda\circ\det_E\), with the finite Steinberg Bessel function in place of the Green cuspidal. On the upper Borel the two finite Bessel functions agree. Both vanish unless the diagonal entries agree, and in the remaining case both give the central character multiplied by the upper additive character. This includes \(q=2\).

For every dual matrix \(S\) in the \(j=1\) integral after the right shear, the first inverse column is \(S^{-1}e_1=(-yH,H)\), including for arbitrary \(g\) and extra row. Thus support in \(N_4E^\times J^0\) forces lattice translation \(d\) and dual determinant degree \(2d\). Removing \(cI_2\) gives \((Sc^{-1})^{-1}e_1=(-1,y^{-1})\). Its reduction lies on the first \(E\)-line because \(h>0\). Hence the finite matrix preserves that line, and the Borel comparison identifies the dual value with \(\Lambda_4(cI_2)\) times the compact Steinberg value at \(Sc^{-1}\), including when the value vanishes. The same Borel agreement without translation holds at ordinary degree zero.

\proofstep{3}{Cuspidal support of the repeated block}\hypertarget{proofstep:2942854}{}  We give the local argument for this repeated block so that neither classification of inertial types nor an implicit choice of extension in the finite Steinberg space is needed here. We use the same \(E\)-coordinate on both copies. Put \(\mathfrak R^i=\frP_2^i\), let \(I\) be the inverse image of the finite upper Borel in \(J^0\), and let \(\xi\) be the scalar character \(\lambda\circ\det_E\) extended by the ordinary law. It is trivial on the two off-diagonal block unipotent subgroups of \(I\). Finite Steinberg has a Borel-fixed vector. We show that each irreducible smooth representation containing \((I,\xi)\) has cuspidal support two unramified twists of \(\tau_0\).

Write \(e\) for normalized projection to \(\xi\), \(w\) for block interchange, \(s=\left(\begin{smallmatrix}0&1\\\pi_E&0\end{smallmatrix}\right)\), \(t=ws\). On this space \(ewe\) is invertible by the finite flag calculation (the normalized off-diagonal averaging operator on the projective line has eigenvalues \(1,-1/q\)). Also \(ese\) is invertible. Indeed \(sIs^{-1}\) has the same diagonal subgroups, with upper ideal \(\OO_E+\mathfrak R^{a-1}\) and lower ideal \(\pp_E+\mathfrak R^{a+1}\), in place of \(\OO_E+\mathfrak R^a,\pp_E+\mathfrak R^a\). The characters agree on the intersection by triangular decomposition. In \(e(se s^{-1})e\) it therefore suffices to average the upper unipotents with entries
\(X\in\mathfrak R^{a-1}/(\mathfrak R^a+\pp_E^{a-1}).\)
For a lower unipotent of entry \(Y\in\mathfrak R^a\) its conjugate by this upper unipotent is in \(I\), and the quotient character is \(\psi_F(\tr_F(H(XY-YX)))\). Indeed the diagonal increments are \(XY,-YX\), the other increments lie in \(\mathfrak R^a\), including \(XYX\) when \(a=1\). Trace duality forces \([H,X]\in\mathfrak R^{1-a}\). On the associated grades \(H\) shifts an odd number of steps, so commuting with it determines the two residue entries of \(X\) from either one. The multipliers \(\pp_E^{a-1}\) already give exactly this line. Thus only the zero coset survives, with positive coefficient. Since \(s^2=\pi_E I_2\) normalizes the character this proves invertibility in both orders.

Now \(ewe\,se=ete\) by factoring \(I\) in lower, diagonal, upper order: the lower factor goes through \(w\) and the upper one through \(s\). Similarly \((ete)^n=et^ne\) by upper, diagonal, lower factorization since \(t\) contracts the upper subgroup and \(t^{-1}\) contracts the lower one. A vector killed by the Jacquet map for the upper block parabolic has zero average over sufficiently large \(t^{-n}(I\cap N_{(2,2)})t^n\). Projecting first over this upper subgroup after translation by \(t^n\) gives \(et^nev=0\) for any such \(\xi\)-vector. This proves injection on those vectors. The two diagonal compact characters in the Jacquet module are precisely the compact restrictions of \(\lambda\). Each forces an unramified twist of \(\tau_0\), by diagonalizing the normalizing field uniformizer and using the extended quadratic type. Exactness of compact projection, the finite length of the Jacquet module and the geometric lemma give the asserted support.

We also verify the action on the whole finite Steinberg copy. In normalized induction from \(\tau_0[z_1]\otimes(\tau_0\delta)[z_2]\), with \([z]\) unramified of uniformizer value \(z\), an ordinary equivariant section is supported on \(P J^0\), \(P=P_{(2,2)}\). In fact for \(W=g^{-1}(F^2\oplus0)\) the trace law must vanish on \(1+X\) for every \(X\) of grade \(\ge a\) mapping into \(W\) and killing \(W\), since this is in the conjugate unipotent radical. Split the chain compatibly with \(W\) by lifting bases of the two successive graded pieces modulo the ground uniformizer. Duality forces the projection of \(H|_W\) to the quotient to have grade \(\ge1-a\). For any nonzero \(v\in W\), the lift in \(W\) of the \(W\)-component of \(Hv\) therefore differs from \(Hv\) by relative grade at least \(m+1-a=a\). The vectors \(v,Hv\) have opposite grades modulo two and span \(Ev\). Keeping \(v\) and making this change to \(Hv\) is realized by \(1+\frP_{\mathfrak A}^a\), using an \(E\)-line complement adapted to the chain. Hence \(W\) is in the orbit of the first line under \(J^0\).

On \(P J^0\) the two inducing ordinary spaces are lines by quadratic intertwining. The finite space after scalar division is the permutation representation on the projective line, by evaluating on \(J^0\) modulo the intersection with \(P\). In particular finite Steinberg occurs once. Evaluation at the identity on its upper-unipotent coinvariant shows that \(cI_2\), normalizing the compact type and centralizing its finite quotient, acts by
\(\lambda(c)^2(-1)^d(z_1z_2)^d=\Lambda_4(cI_2)(z_1z_2)^d .\)
The modulus is one and \(v_E(c)=d\). Exact compact projection passes this action to every contributing generic subquotient, including generalized Steinberg. 

After a common unramified unitary normalization the reference
function on \(N_4J^0\) is smooth and compactly supported modulo
\(N_4\), hence belongs to the Whittaker Schwartz space. Its right
\(J^0\)-translates realize the twisted finite Steinberg type by
the defining matrix coefficient. Apply pointwise Whittaker
inversion \cite[Theorem~7.7]{Delorme13} with the compact type
projector. Equivariance puts every contributing Fourier vector
in that type. They are all fixed by a single open subgroup of
\(J^0\) in its kernel. The finitely many right translates used
in the two integrals still have a common open stabilizer by
intersection of conjugates.

At fixed determinant valuation each integral is consequently a
finite linear combination of evaluations. Indeed small upper-right
blocks bound the last row of \(g\) in the original chart by left
generic equivariance. In the dual chart write the argument as
\(P_0(g)n_+(x e_2^t)\), with \(e_2^t=(0,1)\). Conjugating a
small lower block \(e_1 b\), with \(b\) a row, gives a left upper
unipotent of character \(\psi_F(-b x)\), bounding \(x\).
Moving past this bounded upper block we can use every sufficiently
small lower block \(D\). Its left character
\(\psi_F((Dg^{-1})_{21})\) bounds \(g^{-1}e_1\), hence the last
row of \(g\). In \(g=n\diag(A,B_0)k_0\) with \(k_0\) in a fixed
maximal compact group, the test Whittaker function bounds
\(|A/B_0|\) by right invariance. Since \(|AB_0|\) is fixed and
\(|B_0|\) is bounded above, the integration is over a fixed
compact set modulo the unipotent, also for principal series tests.
The common stabilizer and local constancy give the finite sums.

Thus one can apply the functional equation coefficient by
coefficient in the inversion formula. In the supercuspidal
test case neither block can be an unramified twist of \(B^\vee\).
For a principal series test the two characters pair with blocks
of rank two. Thus every block Euler factor and its dual are one.
The same calculation applies to a generic discrete series
constituent at reducibility, by multiplicativity of gamma factors
on its cuspidal support. The sign \(\omega_B(-1)^3\) in
\cite[Theorem~2.7(iii)]{JPSS} is common to the reference and
the quartic equation. In the inducing family the gamma factor is
\((-1)^d(z_1z_2)^d w_F(\tau_0\times B)^2q^{2d(1/2-s)}\).
Hence the degree-zero original coefficient pairs with the dual
coefficient of degree \(2d\). Right translation by \(c^{-1}I_2\)
in the dual commutes with \(R_y\) and divides by
\(\Lambda_4(cI_2)(z_1z_2)^d\). Restoring the genuine scalar
\(\Lambda_4(cI_2)\) cancels the normalization and leaves
\((-1)^d w_F(\tau_0\times B)^2\) at the centre. The common
nonzero original coefficient \(I_y\) cancels, proving the
identity. See \cite[\S\S3, 8--9]{JPSS}.

\proofstep{4}{Scalar tests and arithmetic reduction}\hypertarget{proofstep:2949342}{}  The standard Godement--Jacquet test at the untwisted coefficient has Fourier support \(H(1+\frP_{\mathfrak A}^a)\). Its normalized phase on the repeated type is \((-1)^m w_F(\tau_0)^2\), by the scalar action of \(H^{-1}I_2\) and the doubled trace. Now take \(B=\chi\boxplus1\) for unitary \(\chi\). Both rank-two standard factors have no tame constituent, and local multiplicativity in the preceding proof gives
\(w_F(\Pi\chi)=(-1)^{\Sw(T_0\chi)}w_F(T_0\chi)^2\), with \(\Sw(\Pi\chi)=2\Sw(T_0\chi)\). Absolute-value twists recover every \(\chi\). On the Weil side the same identities follow from \(U-1-\delta\) and tame twist variation against \(T_0\chi\). This proves all scalar tests for these quartics.

For a supercuspidal \(B\) with rank-two parameter \(T_B\), outside the excluded tame orbit, \(D=T_0\otimes T_B\) has no wild inertia invariants. If \(T_B\) has an intertwiner with \(T_0^\vee\) on wild inertia then its entire two-dimensional restriction is identified, by irreducibility of \(T_0|_{P_F}\). The intertwiner gives a tame twist, which has already been treated. \cite{DeligneHenniart} now gives \(w_F(V\otimes T_B)=(-1)^{\Sw D} w_F(D)^2\). In particular the compact and arithmetic quartic factors agree wherever the squared rank-two comparison and the conductor comparison over the ground field have been established. There is no need for a rank-four induction-compatibility theorem.
\end{proof}

\begin{proposition}[The correspondence for repeated quadratic types]\label{calcs:C3.7}
The quartics whose twist-minimal half-integral simple type repeats a ramified quadratic simple character admit a correspondence preserving the central character and all rank-one and rank-two gamma factors. The construction and inverse are well-defined on isomorphism classes, for every odd residual quadratic Swan conductor and after arbitrary scalar twists.
\end{proposition}
\begin{proof}
The preceding calculations prove the correspondence, with its central character and all rank-one and rank-two gamma factors, for the quartics whose twist-minimal half-integral simple type is obtained by repeating a ramified quadratic simple character. For a test in the tame dual orbit the signed finite Green calculation applies. For the other quadratic supercuspidals use Proposition~\ref{calcs:A2.5}
at equal odd minimal Swan after transferring scalar twists that remain
below that break, and Proposition~\ref{calcs:A2.6} for the remaining
depths and unramified inducing fields. These are comparisons over
\(F\) of both the conductor and the square of the centred factor.
The integral-depth argument there uses only the projected quadratic
test vector of Lemma~\ref{calcs:D1.1}. Substitution in the compact and arithmetic formulas with the factor \((-1)^d\) proves the full signed quartic equality. The standard comparison supplies every scalar test. Multiplicativity gives the other generic rank-two tests. Scalar twists of the quartic follow by transferring the twist to the test. On the arithmetic side an unsquared quadratic comparison over every dyadic ground field for every pair of primitive quadratic representations is unnecessary for this conclusion.

We verify exhaustion of the compact data before recovering
the image. For a repeated ramified quadratic simple character,
the minimal odd case of the maximal simple type theorem
\cite{BK} gives
\[
 J^1=H^1=(1+\pp_E M_2(\OO_E))(1+\frP_{\mathfrak A}^a),
 \qquad
 \mathbf J=E^\times\GL_2(\OO_E)(1+\frP_{\mathfrak A}^a).
\]
The simple character on the first factor of \(J^1\)
comes by \(\det_E\) from a character of \(U_E^1\).
On \(U_E^a\) its value is forced by the ordinary law,
as seen on \(\diag(t,1)\). Extend it to any character
\(\lambda\) of \(E^\times\).
On the compact subgroup \(J^0\) the extension by
\(\lambda\circ\det_E\) and the ordinary character leaves,
after division, precisely an inflated cuspidal representation
\(\rho\) of \(\GL_2(k)\). The scalar multipliers \(xI_2\)
act by scalars since they commute with \(\GL_2(\OO_E)\)
and preserve the ordinary character. Denote their value by
\(\Omega(x)\).

Absorb the square root of the central character of \(\rho\)
into the residue part of \(\lambda\), dividing \(\rho\)
by the corresponding determinant twist. This square root
is unique since \(q-1\) is odd. The resulting Green label
is regular and trivial on \(k^\times\), hence equals
\(\eta^2\) uniquely up to Frobenius since \(q+1\) is odd.
We now have \(\Omega(x)=\lambda(x)^2\) on \(\OO_E^\times\).
For a uniformizer \(\pi_E\) choose
\(\lambda(\pi_E)^2=-\Omega(\pi_E)\).
This gives exactly the scalar law in
Proposition~\ref{calcs:C3.5}. The two choices differ by
the unramified quadratic character pulled back by \(N_{E/F}\).
It fixes \(U\) under twisting because it restricts trivially
to \(W_K\). Every repeated type therefore has a presentation
of the required form.

There is an intrinsic description of the image. At the half-integral twist-minimum it consists of the irreducible \(V\) for which \(V|_{P_F}\simeq\rho^{\oplus2}\) with \(\rho\) irreducible of dimension two. Indeed \(\rho\) is \(W_F\)-stable. In the finite
inertia image on \(V\) the wild image has cyclic quotient
of odd order \(r\). A generator lifts to an element of order
\(r\) by removing the \(2\)-part of the order of any lift.
Choose an intertwiner for this lift on \(\rho\) and scale
its \(r\)-th power to one. There is a unique such choice
of determinant one, since squaring permutes the \(r\)-th
roots of unity. This gives the unique extension to inertia
whose determinant has \(2\)-power order. Its isomorphism
class is therefore Frobenius-stable, and an intertwiner for
Frobenius extends it to a representation \(T\) of \(W_F\). The space \(\Hom_{P_F}(T,V)\) is a tame irreducible representation of dimension two, and the evaluation map identifies its tensor product with \(T\) with \(V\). Diagonalize tame inertia. Its two characters form an orbit of length two under Frobenius; a scalar inertia action could not give an irreducible two-dimensional tame representation. Thus the multiplicity representation is induced from a regular tame character of the unramified quadratic field \(K\). A tame character of \(F^\times\) can be moved between the two tensor factors. Since \(q-1\) is odd, choose it to make the inducing character trivial on \(k^\times\), then use an unramified twist to set its value at \(\varpi\) equal to one. The resulting \(T\) has the same minimal positive break as \(V\), since the multiplicity space is tame, also after any scalar twist. Its locally corresponding quadratic supercuspidal supplies the compact data used above. Conversely the construction has exactly the stated wild restriction. See \cite[Lemmas~4.11--4.12]{DeligneHenniart}.

Independence of the compact output for a fixed \(V\) follows from the local converse theorem with ranks one and two. For the inverse direction the minimum of the pair conductor over quadratic supercuspidal tests is \(8+2m\). Precisely the tame twists of \(\tau_0^\vee\) attain it: the other tests have \(d=m+h>m\) in the compact reduction. The minimizing orbit recovers \(\tau_0\) up to a tame \(\chi\). In the normalized construction \(\det V=(\det T_0)^2\), so equality of central characters gives \(\chi^4=1\). Such a tame character is unramified in residue characteristic two. The centred comparison at the original dual test gives \(\chi(\varpi)^{2m}=1\), because the unshifted centred value is \(+1\) for either finite label. Oddness of \(m\) gives \(\chi^2=1\). The unramified quadratic character fixes the induced tame multiplicity representation. With \(\tau_0\) fixed, the finite Mellin inversion at the aligned tests recovers the Frobenius orbit of \(\eta\). This proves injectivity. For a scalar-twisted presentation one first uses a common minimizing scalar twist: equality of standard conductors under all twists determines the same set of minimizing twists. For clarity, on a minimal presentation the scalar
twists preserving the minimum are precisely those of
Swan \(<a\), by the two unequal breaks and the standard
comparison. Such a twist by \(\xi\) replaces \(H\) by
\(H+C_\xi\) and \(\lambda\) by
\(\lambda(\xi\circ N_{E/F})\), leaving the finite Green
factor unchanged. On \(1+\frP_{\mathfrak A}^a\) all
determinant terms of degree at least two have depth at
least \(a\). On the linear group this is just the norm
of the \(E\)-determinant, including on its scalars.
Thus each presentation after the common minimizing twist
is again of the form used above. This proves the fourth
dyadic class at every odd quadratic Swan conductor.
\end{proof}

\subsection{Optimal approximation and the critical character}

\begin{lemma}[Optimal quadratic approximation of a genuine quartic field]\label{calcs:C3.8}
Let \(D/F\) be a genuine quartic field with unramified quadratic
subfield \(K\), and let \(\sigma\) be the nontrivial automorphism
of \(K/F\). Let \(\alpha\) be a uniformizer of \(D\) with Eisenstein
polynomial \(f(T)=T^2+pT+c\) over \(K\). With \(v(0)=+\infty\), put
\[
 j=\min\{2v_K(p-p^\sigma),\,2v_K(c-c^\sigma)-1\}.
\]
Then the length of \(\OO_D/\OO_F[\alpha]\) and the maximum of \(v_D(h(\alpha))\) over monic Eisenstein quadratics \(h\) over \(F\) are both \(j+1\).
\end{lemma}
\begin{proof}
If \(f=f^\sigma\), then \(f\) itself is an Eisenstein
quadratic over \(F\), \(j=+\infty\), and
\(\OO_F[\alpha]\) has rank two in \(\OO_D\).
Both quantities are infinite. Otherwise \(F[\alpha]=D\):
a proper subfield containing the uniformizer would be
ramified quadratic, forcing its polynomial to be \(f\)
also over \(K\). In the twist-minimal quartic case we thus
have \(D=F[\alpha]\), with \(D/K\) ramified quadratic and
\(H=\varpi^{-a}\alpha\). Here \(v_D(\alpha)=1\), and in a
rational leading collision \(j\ge2\).

For \(h(T)=T^2+p_0T+c_0\) the two terms \((p_0-p)\alpha\) and \(c_0-c\) in \(h(\alpha)\) have opposite valuation parity. In the unramified basis \(1,\epsilon\) with \(\epsilon-\epsilon^\sigma\) a unit, the best valuation of \(z-F\) is \(v_K(z-z^\sigma)\). Choosing the two coefficients independently gives the upper bound and attains it; \(p_0\in\pp_F\) and \(v_F(c_0)=1\) can be maintained. For integral data of this shape the same parity gives \(v_D(f^\sigma(\alpha))=j+1\). The resultant \(\Res(f,f^\sigma)=N_{D/K}(f^\sigma(\alpha))\) has \(K\)-valuation \(j+1\). Comparing the discriminant of \(ff^\sigma\) with the tower discriminant of \(D/K/F\) now gives the length, since \(K/F\) is unramified and \(\OO_D=\OO_K[\alpha]\).

For an individual \(h\) put \(d=v_D(h(\alpha))\). The following four integral vectors span an \(\OO_F\)-lattice of index length exactly \(j+1-d\):
\begin{equation*}
\fitmath{.987\linewidth}{1,\quad\alpha,\quad
\varpi^{-\lfloor d/2\rfloor}h(\alpha),\quad
\varpi^{-\lfloor(d+1)/2\rfloor}\alpha h(\alpha).}
\end{equation*}
Before dividing by the powers of \(\varpi\), the change from \(1,\alpha,\alpha^2,\alpha^3\) is unitriangular. The two exponents sum to \(d\). At \(d=j+1\) this is an actual basis of \(\OO_D\), including the full period-two chain: two vectors have valuation zero and two valuation one. Replacing each valuation-zero vector by \(\varpi\) times that vector gives a sublattice contained in \(\pp_D\) of the same index \(q^2\), hence equal to \(\pp_D\). At every smaller \(d\) the formula gives the exact remaining index after these four divisions. A measure correction alone does not evaluate the Whittaker function of the genuine quartic type.

The same digit gives the exact critical exponent of the stratum. Let \(\mathfrak A\) be the order of the period-two chain in \(\End_F(D)\), with radical \(\frP\); \(k_0(\alpha,\mathfrak A)\) is the largest \(i\) for which some \(z\in\mathfrak A\setminus(\OO_D+\frP)\) has \([\alpha,z]\in\frP^i\). Apply \(\sigma\) coefficientwise in the basis \((1,\alpha)\), writing \(s\) for the resulting semilinear map. It preserves the chain and acts as nontrivial Frobenius on the residue field, so \(s\notin\OO_D+\frP\). The difference of the companion matrices of \(f\) and \(f^\sigma\) has only its second column nonzero and has chain grade exactly \(j\). Thus \(k_0\ge j\).

Conversely each endomorphism has a unique decomposition \(z=z_1+z_2 s\) with \(K\)-linear \(z_i\), respecting every chain ideal. Projection onto the summands uses multiplication by \(\epsilon,\epsilon^\sigma\) and division by the unit \(\epsilon-\epsilon^\sigma\). Suppose \([\alpha,z]\in\frP^{j+1}\). On the \(K\)-linear summand, commuting with the degree-one multiplication by \(\alpha\) on the associated graded forces the two residual scalars at consecutive lattice levels to agree. Hence \(z_1\in\OO_D+\frP\). For \(z_2\) the relation is \(A z_2-z_2 A^\sigma\in\frP^{j+1}\) with \(A=M_\alpha,\ A^\sigma=sAs^{-1}\). The same graded relation, between two invertible degree-one maps, shows that if \(z_2\notin\frP\), it is invertible on every graded piece and is a unit of the chain order. Applying the quadratic polynomial \(f^\sigma\) to this relation gives \(f^\sigma(A)z_2\in\frP^{j+2}\), since \(A,A^\sigma\) both have grade one and \(f^\sigma(A^\sigma)=0\). This contradicts \(v_D(f^\sigma(\alpha))=j+1\). Therefore \(k_0(\alpha,\mathfrak A)=j\) and \(k_0(H,\mathfrak A)=j-2a\). For a genuine simple stratum this is negative. The remaining range with rational leading digit has exactly \(2\le j<2a\). In particular it cannot occur at \(a=1\).

For the signed rank-four comparison first take a quadratic test attached to a maximizing \(h\). Its source lattice and first-column filtration have just been determined. The next two calculations identify the critical character and, in a range uniform in \(a\), the full compact type on that lattice.
\end{proof}

\begin{lemma}[The critical character of the quadratic approximation]\label{calcs:C3.9}
For a maximizing quadratic approximation to a genuine quartic coefficient, the companion defines a ramified quadratic field \(E_0/F\) and the correct chain order over \(E_0\). At relative critical level \(r=2a-j\), with \(1\le r<2a-1\), the difference from the quartic coefficient is represented by an explicit scalar in the unramified quadratic extension of \(E_0\), giving the full first critical character by trace transitivity.
\end{lemma}
\begin{proof}
Fix a maximizing \(h(T)=T^2+p_0T+c_0\). Identify \(D\), as a \(K\)-vector space, with \(K+K\alpha\). Let \(B\) be the companion of \(h\) in this basis, \(B(1)=\alpha\), \(B(\alpha)=-c_0-p_0\alpha\). Inside \(\End_F(D)\) put \(E_0=F[B]\), \(L=K[B]\), \(\gamma=\varpi^{-a}B\), \(\mathfrak B=\mathfrak A\cap\End_{E_0}(D)\). Then \(E_0/F\) is ramified quadratic, \(L/E_0\) unramified quadratic, and \(\mathfrak B\simeq M_2(\OO_{E_0})\). These embeddings use the true chain: \(B\) translates its lattices one step and \(B^2/\varpi\) is an integral automorphism. Write \(U_{\mathfrak B}^i=1+B^i\mathfrak B\). With \(d=j+1,\ r=2a-j,\ m=2a-1\), one has \(1\le r<m\). The difference of the two endomorphisms \(H-\gamma\) has grade \(-r\). Moreover \(k_0(B,\mathfrak A)=1\). Commuting with \(B\) modulo \(\frP^2\) forces the two residual maps on consecutive lattices to agree after transport by \(B\), and every such common map lifts to \(\mathfrak B\). Unequal residual maps give the reverse inequality. Thus \([\mathfrak A,m,r,\gamma]\) is simple and is equivalent at level \(r\) to the stratum of \(H\).

There is an exact formula for the correction on \(\End_{E_0}(D)\). Give \(E_0\) the level-one additive character \(\psi_0(z_0+z_1B)=\psi_F(z_0-p_0z_1)\) for \(z_i\in F\), and put
\begin{equation*}
\fitmath{.987\linewidth}{\zeta=-\varpi^{-a} f(B)/B
       =\varpi^{-a}\big((p_0-p)+(c_0-c)/B\big)\in L.}
\end{equation*}
Then for every \(T\in\End_{E_0}(D)\),
\begin{equation*}
\fitmath{.987\linewidth}{\psi_F\!\left(\tr_F((H-\gamma)T)\right)
 =\psi_0\!\left(\tr_{E_0}(\zeta T)\right).}
\end{equation*}
Indeed write \(T=T_0+T_1B\) with \(T_i\in\End_F(K)\). Put \(b_0=c_0-c,\ b_1=p_0-p\), and let \(M_b\) denote multiplication by \(b\) on \(K\). In \(K+KB\) the difference sends \(u+vB\) to \(\varpi^{-a}(b_0+b_1B)v\). The trace on the left, before applying \(\psi_F\), is therefore \(\varpi^{-a}\tr_F(M_{b_1}T_0+M_{b_0-p_0b_1}T_1)\), where this last trace is on \(K\). Expanding the right side gives precisely the same \(F\)-linear functional, since \(1/B=-(B+p_0)/c_0\).

This is a comparison of the actual truncated simple characters. Given \(\theta_H\) in the quartic type, the recursion for simple characters gives an approximating \(\theta_0\) for \(\gamma\) whose ratio \(\theta_H/\theta_0\) on the common \(H^{\lfloor r/2\rfloor+1}\) is \(1+T\mapsto\psi_F(\tr_F((H-\gamma)T))\). One may take \(\theta_0\) at that truncation; for the minimal \(\gamma\) a full extension is obtained by extending its character on the centralizer units. In particular \(U_{\mathfrak B}^{\lfloor r/2\rfloor+1}\) is contained in the common subgroup. On this entire centralizer subgroup the ratio is exactly \(1+T\mapsto\psi_0(\tr_{E_0}(\zeta T))\). See \cite[(3.2.3)]{BK} and \cite[\S\S7.1, 7.7]{BHLift}.

Write \(d=2s+e,\ e\in\{0,1\}\). The unit \(x=(b_0+b_1B)/(\varpi^sB^e)\in\OO_L^\times\) has residue in \(k_2\setminus k\). Otherwise one could subtract a lift of its residue times \(\varpi^s\) from the constant coefficient of \(h\) for \(e=0\), or from its linear coefficient for \(e=1\), increasing \(v_D(h(\alpha))\). The two polynomials evaluate with the same graded leading digit in the bases \((1,\alpha)\) and \((1,B)\); this follows directly from the opposite valuation parity of \(b_0,b_1\alpha\). Since \(d\ge3\), the altered polynomial would still be Eisenstein. Put \(\kappa=-\overline{c_0/\varpi}\in k^\times\). The valuation and residual coefficient of \(\zeta\) are
\begin{equation*}
\fitmath{.987\linewidth}{v_L(\zeta)=-r,\qquad
 \xi=\overline{B^r\zeta}
    =\kappa^{a-s}\bar x\in k_2\setminus k .}
\end{equation*}
Thus it is a regular unramified-quadratic coefficient over \(E_0\) even when the original normalized square was rational over \(F\). On \(U_{\mathfrak B}^r/U_{\mathfrak B}^{r+1}\) the relative character takes \(1+B^rT\) to \(\Psi(\tr_k(M_\xi\bar T))\), with \(\bar T\in\End_k(k_2)\), \(\Psi=\psi_F|_k\). Changing the maximizing polynomial alters the regular digit only by a ground-field scalar in this normalization. The critical grade and the class of this digit modulo \(k\) therefore have no dependence on a choice of closest polynomial.

One can evaluate the finite orbital sum of this relative character. Put \(\tau=\Tr_{k_2/k}\xi,\ \Delta=N_{k_2/k}\xi\); then \(\tau\ne0\). The orbit of \(M_\xi\) consists of all matrices \(\left(\begin{smallmatrix}u&v\\w&\tau-u\end{smallmatrix}\right)\) with \(u\in k,\ w\in k^\times,\ v=(u(\tau-u)-\Delta)/w\). There are \(q(q-1)\). Hence the sum of \(\Psi(\tr_k(ZY))\) over all such \(Z\) is \(q(q-1)\Psi(y\tau)\) for \(Y=yI\), zero for \(Y\) with distinct split eigenvalues, and \(-q\Psi(y\tau)\) for \(Y=yI+N\) with \(N\) nonzero nilpotent. In the last case put \(N=E_{12}\) and sum first over \(u\), then over \(w\ne0\). The minus sign holds also for \(q=2\). For a nonsplit \(Y\) with trace \(t\) and determinant \(b\), use its companion matrix. If \(\Psi(z)=(-1)^{\Tr_{k/\mathbf F_2}(\omega z)}\), the answer is the two-root expression
\begin{equation*}
\fitmath{.987\linewidth}{\begin{aligned}q\!\!\sum_{\substack{w\in k^\times\\ w=\omega(\tau-tw)^2}}
       \Psi\big(-\Delta/w-bw+t\tau\big).\end{aligned}}
\end{equation*}
Indeed the remaining \(u\)-sum is an additive character sum with linear coefficient \(\omega(\tau/w-t)-(\omega/w)^{1/2}\) in the absolute trace pairing. This gives the condition displayed, with the empty sum equal to zero. Writing \(\eta,\eta^q\) for the eigenvalues of \(Y\), this has the closed form
\begin{equation*}
\fitmath{.987\linewidth}{-q\left\{\Psi\bigl(\Tr_{k_2/k}(\xi\eta)\bigr)+
          \Psi\bigl(\Tr_{k_2/k}(\xi^q\eta)\bigr)\right\}.}
\end{equation*}
For the sign, set \(\delta=\Delta/\tau^2,\ \epsilon=b/t^2,\ A=\omega\tau t\). Irreducibility gives absolute trace one for both \(\delta\) and \(\epsilon\). The permitted \(w\)'s are \(v^2/(\omega t^2)\) for \(v^2+v=A\). If the absolute trace of \(A\) is one, both sides vanish. Otherwise set \(z=\xi/\tau+\eta/t\in k\), so \(z^2+z=\delta+\epsilon\). The absolute trace of the phase exponent at either permitted \(w\) is the trace of \((\delta+\epsilon)v^2+\delta+A\), which is \(1+\Tr_{k/\mathbf F_2}(zA)\). Finally the two relative traces in the formula are \(\tau t z\) and \(\tau t(z+1)\), in either order. This accounts for both occurrences and the sign. The values evaluate one copy of the critical residue orbit. The full quartic calculation below determines its multiplicity and integrates the other layers for the stated test family.
\end{proof}

\begin{proposition}[Reduction of the quartic type below the critical boundary]\label{calcs:C3.10}
When \(1\le r<a\), the genuine quartic compact type associated with a maximizing quadratic approximation reduces to a compact type of \(\GL_2(E_0)\). The true quartic and approximating field groups agree modulo the ordinary subgroup, and the critical-character construction determines the complete compact-induction integrand in this range.
\end{proposition}
\begin{proof}
In this range the preceding computation determines a two-dimensional compact type over \(E_0\) from the true quartic one. Put \(N=1+\frP^a,\ s_0=\lfloor r/2\rfloor+1,\ t_0=\lfloor(r+1)/2\rfloor\). Then \(D^\times N=L^\times N\) as subgroups of \(\GL_4(F)\), with \(U_D^1N=U_L^1N\). Indeed the two uniformizers \(M_\alpha,B\) differ multiplicatively by \(1+\frP^{j-1}\subset N\). Units \(c'+d'M_\alpha,\ c',d'\in\OO_K,\ c'\) a unit, differ from \(c'+d'B\) multiplicatively by \(1+\frP^j\); the same calculation applies on principal units. For the minimal approximating stratum its groups at level one are both \(U_{\mathfrak B}^1N\), since \(m=2a-1\) is odd. The recursive formulas for the genuine quartic groups now give
\begin{equation*}
\fitmath{.987\linewidth}{H^1(H)=(U_L^1U_{\mathfrak B}^{s_0})N,\qquad
 J^1(H)=(U_L^1U_{\mathfrak B}^{t_0})N,\qquad
 D^\times J^1(H)=(L^\times U_{\mathfrak B}^{t_0})N .}
\end{equation*}
In these identities \(N\) is normalized by \(E_0^\times\mathfrak B^\times\).

Choose a character \(\lambda_0\) of \(E_0^\times\) whose determinant character agrees with the compatible \(\theta_0\) on \(U_{\mathfrak B}^{s_0}\). Extend the character \(\psi_\gamma\) of \(N\) to \(J_{\rm sh}=(E_0^\times\mathfrak B^\times)N\) by
\(\Theta_0(bn)=\lambda_0(\det_{E_0}b)\psi_\gamma(n)\). On \(U_{\mathfrak B}^a\) the two prescriptions agree: the determinant's quadratic error paired with \(\gamma\) has positive valuation. Invariance follows because \(b\) centralizes \(\gamma\) and normalizes \(N\). All choices on the centralizer units have to agree at the indicated truncation. The condition on \(N\) alone would allow an extra scalar character there.

Write \(\Lambda\) for the genuine extended maximal simple type of the quartic representation. Since \(r<a\), \(\psi_{H-\gamma}\) is trivial on \(N\), and \(\Theta_0^{-1}\Lambda\) is trivial on \(N\). Its restriction to \(L^\times U_{\mathfrak B}^{t_0}\) gives an honest extended type \(\Lambda_{\rm rel}\) of \(\GL_2(E_0)\). To verify this assertion, its relative simple character lives on \(U_L^1U_{\mathfrak B}^{s_0}\), and on \(U_{\mathfrak B}^{s_0}\) it is precisely \(\psi_0(\tr_{E_0}(\zeta(\cdot-1)))\) by the trace computation. On \(U_L^1\) it supplies the compatible field character. These are the defining conditions of the minimal simple character for \([\mathfrak B,r,0,\zeta]\); its parameter field is \(L\), since \(\overline{B^r\zeta}\) is regular. On \(U_L^1U_{\mathfrak B}^{t_0}\) one obtains the irreducible Heisenberg extension: the original restriction to \(J^1(H)\) is the Heisenberg representation because its finite cuspidal part has rank one, and division by \(\Theta_0\) and descent preserve irreducibility. An extension from this group to \(L^\times U_{\mathfrak B}^{t_0}\) is a genuine extended maximal type, with the actual residual character and uniformizer value included. This supplies its central action even when \(r\) is even and its restriction to the inducing group has dimension greater than one.

Transitivity of compact induction now gives the exact compact realization of the quartic representation from \(J_{\rm sh}\), with type
\begin{equation*}
\fitmath{.987\linewidth}{\Theta_0\ \otimes\
 \operatorname{Infl}\!\left(
 \Ind_{L^\times U_{\mathfrak B}^{t_0}}^{E_0^\times\mathfrak B^\times}
     \Lambda_{\rm rel}\right).}
\end{equation*}
Inflation here means pullback modulo \(N\); the inner representation is trivial on \(U_{\mathfrak B}^a=N\cap\mathfrak B^\times\). Its dimension is \((q-1)q^r\): the index is \((q-1)q^{2t_0-1}\) and the Heisenberg dimension is one for odd \(r\), \(q\) for even \(r\). Both follow by reduction modulo \(B^{t_0}\); in the even case the symplectic quotient has dimension two over \(k\).

For every \(r<a\) this also specifies the multiplicity in the finite integral at depth \(r\). On \(1+B^rT\) the trace of the inner induced representation equals \(q^{r-1}\) times the orbital sum at \(\bar T\) computed above. Indeed each coset contributes the scalar character of its conjugate of \(M_\xi\), with the Heisenberg dimension as multiplicity. Reduction of \(\mathfrak B^\times\) is transitive on the \(q(q-1)\) residual conjugates; division of the total dimension by their number gives \(q^{r-1}\). Its finite Fourier transform with probability measure is \(q^{r-1}\) times the indicator of the regular elliptic orbit, with the sign immaterial in residue characteristic two.

For \(r=1\) the relative type is a character of \(L^\times U_{\mathfrak B}^1\). Its actual field value can also be read directly. For \(\ell=u+vB\in L^\times\), \(u,v\in K\), let \(\ell_D=u+vM_\alpha\in D^\times\). The element \(n=\ell_D^{-1}\ell\) lies in \(N\): by the opposite parity of the two terms, the relative error has grade at least \(j-1\), including nonunits. Consequently
\(\Lambda_{\rm rel}(\ell)=\Lambda(\ell_D)\psi_\gamma(n)/\lambda_0(N_{L/E_0}\ell)\).
This retains the uniformizer correction. For the relative supercuspidal \(\pi_{\rm rel}\) of \(\GL_2(E_0)\) the same coefficient gives its signed centred standard factor after every tame twist \(\chi\):
\(w_{E_0}(\pi_{\rm rel}\chi)=\psi_0(\Tr_{L/E_0}\zeta)/(\Lambda_{\rm rel}(\zeta)\chi(N_{L/E_0}\zeta))\), with Artin conductor four. The ordinary Godement--Jacquet test on \(1+B\mathfrak B\) has Fourier support \(\zeta+\mathfrak B=\zeta(1+B\mathfrak B)\); evaluation on that coset gives the formula. For \(r>1\) the representation formula above continues to hold as stated. These compact-induction and critical-character identities give an explicit integrand for the genuine quartic comparison. The following calculations give the standard factor for every scalar and the signed pair factor for the quadratic tests attached to this approximation.
\end{proof}

\begin{proposition}[Scalar comparison below the critical boundary]\label{calcs:C3.11}
For the genuine quartic family with \(1\le r<a\), every extension
of the scalar action on \(E_0^\times U_L^1 N_K\) to
\(L^\times N_K\), where \(N_K=N\cap\GL_2(K)\), gives the same
standard local factors as the quartic type after every scalar twist. Their Euler factors are one; the common Artin conductors are \(4+2m\) in the lower range and \(4+4h\) for a dominating scalar twist of depth \(h\).
\end{proposition}
\begin{proof}
Continue with \(1\le r<a\). By Proposition~\ref{calcs:C3.10},
now using the same approximation inside \(\End_K(D)\),
\[
 D^\times N_K=L^\times N_K,\qquad
 F^\times\langle M_\alpha\rangle U_D^1 N_K
     = E_0^\times U_L^1 N_K .
\]
Indeed \(M_\alpha B^{-1}\in N_K\) since \(j-1\ge a\).
On the second group the quartic type \(\Lambda\) acts by
scalars. The ordinary action on \(N_K\) has coefficient
\(\gamma\), equivalently \(H\) since \(a>r\). The action on
\(U_L^1\) is given by the simple character, and on
\(E_0^\times\) it is the product of \(\lambda_0^2\) and
\(\omega_{\rm rel}\), the central character of the relative
type. The first group modulo the second is \(k_2^\times/k^\times\).
Extensions exist by choosing the residue character on
\(k_2^\times\) above the given character on \(k^\times\):
the ordinary character is invariant under \(L^\times\)
and the prescriptions already agree on \(U_L^a\).
There are \(q+1\) choices, whether or not the corresponding
weight occurs in \(\Lambda\).

Write \(\lambda_D\) for the restriction of any such extension
to \(D^\times\), and \(\pi_K\) for the compact induction
of the extension from \(D^\times N_K\). This is the minimal odd quadratic
type over \(K\) since \(v_D(H)=-m\). Let \(R\) be its
rank-two parameter and \(V=\Ind_{W_K}^{W_F}R\).
Act on \(L\) by \(\sigma\) fixing \(E_0\).
On \(U_L^r\) all extensions have the same character
\[
 u\longmapsto \lambda_0(N_{L/E_0}u)
       \psi_0(\Tr_{L/E_0}(\zeta(u-1))).
\]
Its quotient by its conjugate has last coefficient
\(\xi-\xi^\sigma\ne0\). If the two compact inductions differed by an unramified
twist, their extended characters would intertwine. Both
restrict to the ordinary character of \(\gamma\) on \(N_K\),
and this character has intertwining group \(L^\times N_K\)
by the minimal odd simple-character theorem \cite{BK}.
Indeed its centralizer over \(K\) is \(L^\times\) and
the two principal groups \(H^1,J^1\) are both \(U_L^1N_K\).
An inner conjugation in \(L^\times N_K\) fixes a character,
and the twist is trivial on \(U_L^r\). This contradicts
the nonzero last coefficient. Thus \(R\) and \(R^\sigma\)
are inertially distinct by rank-two twist compatibility.
In particular \(V\) is irreducible and has determinant
\(\det R|_{F^\times}=\omega_\Pi\), as the induction sign
is squared.

For every quasicharacter \(\chi\) of \(F^\times\),
\begin{equation*}
\fitmath{.987\linewidth}{\gamma_F(s,\Pi\chi,\psi_F)
 =\gamma_K(s,\pi_K(\chi\circ N_{K/F}),\psi_K)
 =\gamma_F(s,V\chi,\psi_F),\qquad
 \psi_K=\psi_F\circ\Tr_{K/F}.}
\end{equation*}
The scalar tests therefore do not choose the residue character.
At odd \(r\) only one extension occurs in the type, while
at even \(r\) the next lemma selects the one omitted there.

Here are the two direct Godement--Jacquet calculations. Set \(h=\Sw(\chi)\), with \(h=0\) also for unramified characters, and take an ordinary coefficient \(C_\chi\in F\) for a wild \(\chi\), zero for a tame or unramified \(\chi\). Put \(Z=H+C_\chi,\ z_0=\gamma+C_\chi\). The element \(z_0\in E_0^\times\) is central on the relative type. Its chain valuation is \(-m\) if \(h<a\), and \(-2h\) if \(h\ge a\). Since \(H-\gamma\) has grade \(-r\) and \(r<a\), \(z_0^{-1}Z\in N\). In fact \(z_0^{-1}Z\in N_K\) by \(K\)-linearity.
Thus \(Z\in D^\times\cap E_0^\times U_L^1N_K\) and
\(\Lambda(Z)=\lambda_D(Z)I\) for every extension.
The same applies at \(H\).

For \(h<a\), the ordinary Fourier test on \(1+\frP^a\) sees the single coset \(Z(1+\frP^a)\), because the trace dual of \(\frP^a\) for the level-one character is \(\frP^{1-a}\). The identical period-two calculation in \(\End_K(D)\) gives \(ZN_K\). The root number in both fields is
\(\psi_F(\Tr_{D/F}Z)/(\lambda_D(Z)\chi(N_{D/F}Z))\).
For \(h\ge a\), compare with the scalar coefficient \(C_\chi\) using the test on \(1+\frP^{h+1}\). The Fourier supports are \(Z(1+\frP^h)\) and \(C_\chi(1+\frP^h)\). At \(1+Y\) on the middle shell the genuine type is ordinary with value \(\psi_F(\tr_F(HY))\); this cancels the difference of the two Fourier phases. The same integral of \(\chi(\det(1+Y))^{-1}\psi_F(C_\chi\tr_F Y)\) remains for the source and its reference within each field. Thus, after division by \(w_F(\chi)^4=w_K(\chi\circ N_{K/F})^2\), both centred constants equal
\(\psi_F(\Tr_{D/F}H)/(\lambda_D(Z)\chi(N_{D/F}Z/C_\chi^4))\).
The reference equality follows by rank-one unramified induction and squaring. Both Euler factors are one; the common conductors over \(F\) are \(4+2m\) in the lower range and \(4+4h\) in the upper. Local induction of Weil constants has multiplier \(\lambda_{K/F}(\psi_F)^2=1\), giving the final equality. This proves the standard-factor comparison for a genuine quartic defining field throughout this range, including all high twists.
\end{proof}

\subsection{The closest quadratic test and its variations}

\begin{lemma}[The closest quadratic test below the critical boundary]\label{calcs:C3.12}
For \(1\le r<a\), the quadratic test supplied by the maximizing approximation, and all its tame twists, give the full signed compact--arithmetic factor identity. The centred value includes the ramified uniformizer phase of the genuine quartic field character.
\end{lemma}
\begin{proof}
The preceding compact-type reduction gives the full signed \(\GL_4(F)\times\GL_2(F)\) factor for the quadratic test furnished by the approximation, and for all its tame twists. We use the compatible \(\lambda_0\) chosen above. Let \(\tau_0\) be the rank-two supercuspidal over \(F\) with coefficient \(\gamma=\varpi^{-a}B\in E_0\) and character \(\lambda_0\). Let \(\pi_{\rm rel}\) and \(\omega_{\rm rel}\) denote the relative supercuspidal over \(E_0\) and its central character. Put \(S=\gamma B^{-r}\), \(d_0=m+r=-v_{E_0}(S)\), \(\psi'_0=\psi_0(B^{-r}\,\cdot)\). For tame \(\nu\) on \(F^\times\) put \(\nu_0=\nu\circ N_{E_0/F}\). With the candidate \(V\) specified below, the result is
\begin{equation*}
\fitmath{.987\linewidth}{\begin{aligned}
 \gamma_F(s,\Pi\times\tau_0^\vee\nu,\psi_F)
 &=\gamma_F(s,V\otimes T_0^\vee\nu,\psi_F)\\
 &=q^{\,2d_0(1/2-s)}
 \omega_{\rm rel}(S^{-1})\,\nu_0(S^{-2})\,
 w_{E_0}(\pi_{\rm rel}\nu_0,\psi'_0),\\
 L_F&=1,\qquad a_F=8+2(m+r).
\end{aligned}}
\end{equation*}
Here \(T_0\) is the local rank-two parameter of \(\tau_0\). The low positive depths \(r\) may be odd or even. All normalizations below use \(q=|k|\).

\proofstep{1}{The relative Whittaker function}\hypertarget{proofstep:2979570}{}  Write \(\rho\) for the inner induced representation of \(E_0^\times\mathfrak B^\times\) in the compact-type reduction. Its restriction to \(\mathfrak B^\times\) is trivial on \(U_{\mathfrak B}^{r+1}\), by normality and the ordinary action at depth \(r+1\). On the finite upper subgroup \(n(\OO_{E_0}/B^{r+1})\) its restriction contains each primitive additive character exactly once. Indeed on the last digit \(n(B^r y)\) the characters are obtained from the elliptic orbit of \(M_\xi\). Every matrix in the orbit has nonzero lower-left entry because it has no \(k\)-eigenline. Thus every upper character present is primitive. The unit diagonal group permutes all primitive characters transitively, and their number equals \(\dim\rho=(q-1)q^r\). Choose a normalized matrix coefficient \(J_\rho\) at the \(\psi'_0\)-line. Extending it by left upper Whittaker equivariance to \(N_2(E_0) E_0^\times\mathfrak B^\times\), and by zero elsewhere, gives a true Whittaker vector of \(\pi_{\rm rel}\). This follows directly from compact induction, by integrating an inducing section against \(\psi_0'^{-1}\) over the upper subgroup modulo its intersection with the inducing group. This construction applies to even \(r\) with the full Heisenberg representation.

\proofstep{2}{Physical rank-four integral}\hypertarget{proofstep:2980872}{}  We use \((1,B^r\zeta)\) as an integral \(E_0\)-basis of the multiplicity space \(L\). Its residual basis is independent by regularity. In the corresponding two \(E_0\)-lines take the \(F\)-bases \((1,\gamma)\) and \((S,S\gamma)\). The middle upper root on an \(E_0\)-unipotent \(n(z)\) is then the \(\gamma\)-coordinate of \(Sz\); it induces exactly \(\psi'_0(z)\). Indeed the \(\gamma\)-coordinate of \(\gamma x\) gives \(\psi_0(x)\). On intersection with the physical upper group the two diagonal unipotent blocks fix respectively \(1,S\). Each is \(E_0\)-linear modulo \(\frP_2^a\), where \(\frP_2\) denotes the chain radical on a single \(E_0\)-line. Thus each is the identity modulo that ideal. The cross-block is an integral \(E_0\)-multiplier modulo \(\frP_2^a\). Remove that upper multiplier. On the remaining ordinary subgroup the middle root is trivial under \(\psi_F\), by the bound \(\lceil(a-r)/2\rceil\ge1\), while the other two upper roots give precisely \(\tr_F(\gamma(g-1))\). Consequently the compactly supported Whittaker function obtained from \(\Theta_0 J_\rho\) on \(N_4J_{\rm sh}\) is a true quartic Whittaker function. We use the genuine opposite quadratic Whittaker vector of \(\tau_0^\vee\nu\).

In the ordinary \(j=0\) integral the quadratic support leaves a field variable \(t\in E_0^\times\) and its ordinary subgroup. The fixed covector forces zero lattice translation and \(t\) a unit. The relative value is \(J_\rho(\diag(t,1))\), which vanishes unless \(t\in U_{E_0}^{r+1}\) by covariance against every \(n(u),\ u\in\OO_{E_0}\). It is one on this subgroup. The two field characters cancel there. Normalize its quotient volume to one.

In the dual \(j=1\) integral the quadratic ordinary factor is absorbed on the right as in the repeated-type calculation. In common \(E_0\)-coordinates the remaining matrix is \(Q=\left(\begin{smallmatrix}0&S^{-1}\\ St&L_1\end{smallmatrix}\right)\), \(L_1(S)=0\), and \(Q^{-1}e_1=(0,S)\). This fixes the quartic lattice translation \(d_0\) and forces \(t=S^{-2}z\) with \(z\in\OO_{E_0}^\times\). Right division by the scalar \(S^{-1}\) leaves \(\left(\begin{smallmatrix}0&1\\ z&Z\end{smallmatrix}\right)\) with \(Z=L_1M_S,\ Z(1)=0\). On support the lower unipotent fixes \(S\) and is \(E_0\)-linear modulo \(\frP_2^a\), as one sees from the lower-left block and \(z\) a unit. It must therefore be the identity modulo \(\frP_2^a\). The lower-right block then forces \(Z\) to be \(E_0\)-linear modulo the same ideal, hence \(Z\in\frP_2^a\) since \(Z(1)=0\). Conversely this condition suffices by a right ordinary shear. The remaining relative matrix is \(s_z=\left(\begin{smallmatrix}0&1\\ z&0\end{smallmatrix}\right)\).

For the extra row \((x_1,x_2)\), acting in the quadratic variable \(G\), one has \(Z(\gamma)=-S G(x_1+x_2\gamma)\). Consequently the condition is \(Z(\gamma)\in\pp_{E_0}^{1-a}\). In the integral coordinates \((1,B)\) this lattice has self-dual coordinate volume \(q^a\), and the row map has Jacobian \(q^{d_0+a}|\det G|\). Its volume is therefore \(q^{-d_0}|\det G|^{-1}\). The dual determinant has valuation \(2d_0\). These give the full factor \(q^{2d_0(1/2-s)}\). The JPSS central sign cancels \(\lambda_0(-1)\) from the determinant of \(s_z\), and the remaining scalar is \(\omega_{\rm rel}(S^{-1})\nu_0(S^{-2})\).

The remaining integral is exactly
\(\sum_{z\in(\OO_{E_0}/B^{r+1})^\times}\nu_0(z)J_\rho(s_z)\),
with counting measure after the direct normalization.
Indeed \(K_a=1+\frP_2^a\) is normalized by field multipliers.
The direct domain modulo \(N_2\) is \(U_{E_0}^{r+1}K_a\).
Its right translates by \(S^{-2}z\) are disjoint for the
indicated classes. Equality of last rows modulo the ordinary
group would force the ratio of the units to be one modulo
\(\pp_{E_0}^{r+1}\), since \(r+1\le a\).
Right invariance gives each translate mass one. For the genuine \(\GL_2(E_0)\times\GL_1(E_0)\) functional equation at \(\psi'_0\), the ordinary compact Whittaker vector just constructed restricts on the diagonal to \(\mathbf1_{U_{E_0}^{r+1}}\). In the dual its first-column and determinant constraints give \(s_z\) for \emph{all} unit classes, with the same quotient measure. The scalar sign is \(\nu_0(-1)=1\). Thus the sum is exactly \(w_{E_0}(\pi_{\rm rel}\nu_0,\psi'_0)\). Its spectral exponent is zero since both relative integrals have unit determinant. This proves the compact formula without evaluating a pointwise finite-ring Bessel function.

\proofstep{3}{Selection and comparison of the Weil candidate}\hypertarget{proofstep:2985081}{}  Write the local rank-two parameter of \(\pi_{\rm rel}\) over \(E_0\) as \(\Ind_{W_L}^{W_{E_0}}\vartheta\). This is the explicit unramified-quadratic case of rank-two LLC. The character \(\vartheta\) has conductor \(r+1\), and its last-digit coefficient on \(L\) is regular, up to the choice of conjugate inducing character. In the rank-two construction its restriction to principal units gives the simple field character; the unramified quadratic rectifier has trivial restriction to units. Denote by \(\delta_L(\ell)=(-1)^{v_L\ell}\). On \(L^\times N_K\subset\GL_2(K)\) use the ordinary character of \(\gamma\) and the field character
\begin{equation*}
\fitmath{.987\linewidth}{\lambda_S(\ell)=
 \lambda_0(N_{L/E_0}\ell)\,\delta_L(\ell)\,\vartheta(\ell).}
\end{equation*}
They agree on \(U_L^a\) since \(r+1\le a\). This defines a true odd-level quadratic compact type over \(K\). Write \(R\) for its locally corresponding parameter and set \(V=\Ind_{W_K}^{W_F}R\). Changing \(\vartheta\) to its conjugate gives the same \(V\). Changing the extension \(\lambda_0\) with its required truncation fixed twists \(\pi_{\rm rel}\) by the inverse determinant character, cancelling the change in \(\lambda_S\). Choose the conjugate whose principal character agrees with
the relative type in the chosen embedding. On \(U_L^1\)
the formula then gives the genuine simple character.
On \(E_0^\times\) it gives \(\lambda_0^2\omega_{\rm rel}\)
by \(\omega_{\rm rel}=\delta_{L/E_0}\vartheta|_{E_0^\times}\).
Thus it is one of the extensions of
Proposition~\ref{calcs:C3.11}. This proves the determinant,
irreducibility and all standard comparisons for this choice.
See \cite[\S\S19, 34.4, 39]{BHGL2}.

The candidate is also independent of the maximizing polynomial \(h\) for the fixed genuine quartic type. It can be read off on \(D^\times N_K\). On \(U_D^1\) and on the uniformizer \(M_\alpha\) use their scalar action in \(\Lambda\), and on \(N_K\) use the ordinary character. These actions are scalar because \(U_D^1\subset H^1(H)\) and \(M_\alpha B^{-1}\in N_K\), with \(B\) central on the relative representation. When \(r\) is odd use the character of \(\Lambda\) on the Teichm\"uller subgroup \(k_2^\times\). When \(r\) is even use the unique character of \(k_2^\times\) extending the prescribed \(k^\times\)-character that does not occur in \(\Lambda|_{k_2^\times}\).

To prove the even rule, use the rank-two unramified-field construction for the relative type. Its admissible-pair character is \(\delta_L\vartheta\). On \(U_L^1\) it gives the relative simple character. On \(E_0^\times\) it gives the relative central character. Divide the residue action of the relative type by
\(\vartheta|_{k_2^\times}\). In the unramified rank-two
type construction this leaves the extension of \(2\)-primary
determinant, so its determinant on the odd residue torus
is one. It factors on units through \(k_2^\times/k^\times\).
The symplectic quotient at \(r/2\) is
\(\End_k(k_2)/k_2\), represented by maps \(x\mapsto b x^q\).
Conjugation by \(s\) sends \(b\) to \(s^{1-q}b\).
Every nonidentity class thus fixes only zero. By
Lemma~\ref{rev-period-torus} the dimension-\(q\) representation
omits one weight and has each other weight once.
The product of all characters of this cyclic group is trivial
by oddness. Determinant one forces the omitted character
to be trivial. Restoring \(\vartheta\) and the determinant
character of \(\Theta_0\) gives the missing weight
\(\lambda_S|_{k_2^\times}\), also for \(q=2\).
In odd level the relative type is itself the admissible-pair character on \(L^\times\). Finally \(D^\times N_K=L^\times N_K\), \(U_D^1N_K=U_L^1N_K\), and the Teichm\"uller subgroups coincide as subgroups of \(K^\times\). Thus these prescriptions on \(D^\times N_K\) agree with the type defined using \(h\), for the compatible orientation of \(L\). They involve only the original inducing representation and its ordinary coefficient. In particular all maximizing choices furnish tests for the same induced quartic parameter, up to conjugacy. See \cite[(19.3.1), (19.4.1), Corollary~19.4 and \S34.4]{BHGL2}.

The compact character of \((T_0)_K\) is
\(\delta_L(\lambda_0\circ N_{L/E_0})\) by
Proposition~\ref{prop:tamelabel}. Against its dual twisted by \(\nu\) the product character in the common-group Tate formula is therefore exactly \(\vartheta(\nu\circ N_{L/F})\). The JPSS sign at \(-1\) over \(K\) is one because \(N_{K/F}(-1)=1\). Here we use Lemma~\ref{calcs:A2.3} and the common-group
case of Proposition~\ref{calcs:A2.4} over \(K\). Both
inputs have odd Swan \(m\) and the ordinary characters
are opposite on the same group. This calculation applies
also to primitive inputs. The resulting Tate additive character is
\(z\mapsto\psi_F(\Tr_{L/F}(z/(\gamma-\bar\gamma)))\), where \(\bar\gamma\) is quadratic conjugation over \(F\) in \(E_0\). The equality \(\psi_0(x)=\psi_F(\Tr_{E_0/F}(Bx/(B-\bar B)))\) identifies it with \((\psi'_0\circ\Tr_{L/E_0})(S^{-1}z)\). Scaling introduces \(\vartheta(S^{-1})\nu_0(S^{-2})\) at the centre. Replacing \(\vartheta(S^{-1})\) by \(\omega_{\rm rel}(S^{-1})\) introduces \((-1)^{m+r}\), while unramified induction \(L/E_0\) at \(\psi_0'\) introduces \((-1)^{r+1}\). They cancel because \(m\) is odd. The induction constant of \(K/F\) is raised to an even power and also disappears. The exponent over \(K\) is \(2a-2+(r+1)=m+r\), and its residue cardinality is \(q^2\). This proves the displayed signed equality over \(F\).

More generally take any character \(\chi\) of \(E_0^\times\) trivial on \(U_{E_0}^{r+1}\). Give the quadratic test \(B_\chi\) the opposite coefficient \(-\gamma\) and the true field character \(\lambda_0^{-1}\chi\) on the same ramified compact group, and write \(T_\chi\) for its rank-two parameter. This is a genuine test since \(r+1\le a\). The same argument gives
\begin{equation*}
\fitmath{.987\linewidth}{\gamma_F(s,\Pi\times B_\chi,\psi_F)
 =\gamma_F(s,V\otimes T_\chi,\psi_F)
 =q^{2(m+r)(1/2-s)}\,
   \omega_{\rm rel}(S^{-1})\chi(S^{-2})\,
   w_{E_0}(\pi_{\rm rel}\chi,\psi'_0).}
\end{equation*}
Indeed the direct integral is still nonzero on \(U_{E_0}^{r+1}\). In the dual the factor \(\chi(-1)\) left from the two central characters is exactly the \(\GL_2(E_0)\times\GL_1(E_0)\) functional-equation sign. The odd-level quadratic restriction formula applies to the full character \(\lambda_0^{-1}\chi\), giving \(\delta_L((\lambda_0^{-1}\chi)\circ N_{L/E_0})\). Therefore the Tate character is \(\vartheta(\chi\circ N_{L/E_0})\). Its last digit is still regular: a character pulled back by the unramified norm adds a scalar coefficient in \(k\) on that digit. The exponent and the two unramified signs are the same as before. This includes wild relative characters at every level through \(r\), independently of whether they descend to \(F^\times\) by norm.

At \(r=1\) the residual calculation can be written as a single scalar. With \(C=B\zeta\) a unit, \(\Lambda_{\rm rel}\) the genuine field character, and \(\nu\) tame as in the first formula, the centred value is
\begin{equation*}
\fitmath{.987\linewidth}{\psi_0(\Tr_{L/E_0}\zeta)\,
  [\,\Lambda_{\rm rel}(\nu\circ N_{L/F})\,](S^{-1}C^{-1}).}
\end{equation*}
In fact the finite relative Mellin sum includes both digits of each \(z\in(\OO_{E_0}/B^2)^\times\). Let \(\eta\) be \(\Lambda_{\rm rel}\) on Teichm\"uller units, \(\xi=\bar C\), and \(\tau=\Tr_{k_2/k}\xi\). In the physical normalization \(\psi'_0(x_0+B x_1)=\psi_F(x_1)\). For \(z=z_0(1+Bz_1)\) the upper Whittaker projection on the last digit selects the conjugates of \(M_\xi\) with lower-left entry one. They are indexed by \(v\in k\) as in the orbit calculation. Commutation of \(s_z n(u)\) with that conjugate modulo \(B\) requires \(z_0N(\xi-v)=1\) and inner upper digit \(u=\tau\); the remaining last-digit phase is \(\Psi((\tau-v)z_1)\). Thus the sum after multiplying by \(\bar\nu(z_0)^2\) forces \(v=\tau\) by orthogonality and gives \(\eta(\xi)^{-1}\bar\nu(N\xi)^{-2}\). Equivalently the relative rank-two integral gives \([\Lambda_{\rm rel}(\nu\circ N_{L/F})](C^{-1})\psi'_0(\Tr_{L/E_0} C)\). Multiplication by the true field scalar at \(S^{-1}\) gives the displayed centred value. This evaluation includes the ramified uniformizer phase.
\end{proof}

\begin{lemma}[Higher relative characters on the common quadratic field]\label{calcs:C3.13}
For \(r<a\), let a character of the common quadratic field have Swan conductor \(h\) with \(r<h<a\). The shifted compact integral agrees with the centred arithmetic factor, has Artin conductor \(8+2(m+h)\), and has trivial Euler factor.
\end{lemma}
\begin{proof}
\proofstep{1}{Conductor comparison on the common quadratic field}\hypertarget{proofstep:2994226}{}  Keep \(r<a\), \(B_\chi\) as above, and let \(h=\Sw_{E_0}(\chi)\) now satisfy \(r<h<a\). This covers the rest of the characters trivial on \(U_{E_0}^a\). The compact and arithmetic conductors both equal \(8+2(m+h)\), with both Euler factors one.

Indeed right translate the quartic Whittaker vector by the upper \(E_0\)-shear \(R_y=n(y)\) in the multiplicity space. For \(v_{E_0}y=r-h\) the ordinary integral, with the same volume normalization, becomes
\begin{equation*}
\fitmath{.987\linewidth}{I_y=\int_{U_{E_0}^{r+1}}\chi(t)\psi_0(B^{-r}y t)\,d^\times t .}
\end{equation*}
The physical upper-coordinate multiplier is the \(\gamma\)-coordinate of \(g(yS)\). On the quadratic ordinary subgroup its error has \(E_0\)-valuation at least \(a-m-h\ge1-m\), at which the \(\gamma\)-coordinate pairs trivially with \(\psi_F\). The support in \(t\) and determinant degree zero are unchanged. Some \(I_y\) at this valuation is nonzero by finite additive Fourier inversion on \(1+\pp_{E_0}^{r+1}\) modulo \(\pp_{E_0}^{h+1}\). Indeed for an additive coefficient of valuation below \(-h\), summation on \(U_{E_0}^{h+1}\)-cosets vanishes. At valuation above \(-h\), translation by an element of \(U_{E_0}^h\) nontrivial under \(\chi\) gives zero. On this additive coset multiplicative measure is a constant multiple of additive measure. In particular a translated vector always exists throughout this range.

After the shear the first inverse column in the dual is \((-yS,S)\); its valuation fixes the lattice translation \(m+h\). Hence the nonzero dual has just the determinant degree \(2(m+h)\), proving the compact conductor by the functional equation. The quadratic restriction of \(B_\chi\) has the same ordinary coefficient as before, since \(\chi\) is trivial on \(U_{E_0}^a\). On the arithmetic side the common-group Tate character over \(L\) is \(\vartheta(\chi\circ N_{L/E_0})\). Its Swan conductor is \(h\) since \(h>r\) and \(L/E_0\) is unramified. The \(K\)-exponent is \(2a-2+(h+1)=m+h\), proving equality.

\proofstep{2}{Signed comparison for \(r<h<a\)}\hypertarget{proofstep:2996340}{}  Put \(E=E_0,\ H=\gamma,\ \ell(x_0+x_1H)=x_1,\ n=r+1,\ k=h-r\). We use the split reference in the proof of Lemma~\ref{calcs:C3.15} below. Its spectral argument depends only on the inducing type. Here the two quadratic factors have labels \(\lambda_0,\lambda_0\omega_{\rm rel}\). Both pairs with the test have degree \(m+h\) by the common-group Tate formula, since their field characters are \(\chi,\chi\omega_{\rm rel}\) with \(h>r\). Thus neither lies in the tame dual orbit. The normalizing \(cI_2\), \(c=(Sy)^{-1}\), commutes with both upper and lower \(E\)-shears. The split spectral action at \(c\) and its unramified shifts therefore cancel at the same two degrees as in that proof. For this application the following alignment replaces the argument there for an outside test.

We give the common dual domain with its measure. Write
\(d=m+h,\ u=y^{-1},\ K_a=1+\frP_2^a\), so \(a-k\ge n\).
Use the further right factor \(n_-(-u)\) after \(n(y)\).
For \(k\ge n\) this factor fixes the primitive vector.
Write \(M_b\) for multiplication by \(b\) on \(E\) and use
the dual matrix of Lemma~\ref{calcs:C3.12}, with lower row
\((M_S G,L_1)\), \(L_1(S)=0\). On the test support take
\(G=M_t k_0\), \(k_0\in K_a\), modulo the left unipotent.
The first inverse column after the two shears is
\((-yS,0)\). The lattice translation is therefore \(d\),
and comparison of determinants gives \(t=c^2z\),
\(z\in\OO_E^\times\).
Put \(\rho=S^{-1}(k_0-I)(yS)\in\pp_E^{a-k}\).
Replacing \(G\) by \(M_t\) and \(L_1\) by
\[
 L_y=L_1+M_{St}\big((k_0-I)M_y-M_\rho\big)
\]
leaves the right factor \(n(\rho)\diag(k_0,I)\) just before
\(n_-(-u)\), by multiplication. This is a translation on the row
space since \(L_y(S)=0\). The first factor is trivial on the relative
type, even after conjugation by \(n_-(-u)\). The second has the
ordinary value cancelling that of the test, since this conjugation
preserves the ordinary character.

Divide on the right by \(cI_2\) in the multiplicity space.
Write \(Z=L_y M_{1/c}\), so \(Z(u)=0\), and uniquely
\(Z=M_{zu}(b\otimes\ell)M_y\). Put \(A=I+b\otimes\ell\).
The normalized matrix including the lower translation is
\[
 R=\begin{pmatrix}
 -I&M_y\\ -M_{zu}(b\otimes\ell)&M_{zu} A M_y
 \end{pmatrix}.
\]
If \(R\in N_4 J^0\), write its lower row as
\(n_2[j_{21}\ j_{22}]\), with \(j\in J^0\).
Then \(j_{21}(1)=0\), whence \(j_{21}\in\frP_2^a\)
by field linearity modulo that ideal, and \(j_{22}\) is a chain
unit. Since \(M_z=n_2(j_{22}+j_{21}M_y)\), also \(n_2\) is a
chain unit. Thus \(b\in\pp_E^{a-k-m}\), using \(v_E H=-m\).
Conversely on this lattice the second diagonal block is a unit.
Write \(R_{ij}\) for the blocks of \(R\).
Since \(R_{22}^{-1}R_{21}\in\frP_2^a\), the right lower
shear in block elimination has trivial ordinary character.
The first diagonal block after elimination is
\[
 -I-R_{12}R_{22}^{-1}R_{21}=-I+A^{-1}(b\otimes\ell)=-A^{-1}.
\]
The left upper shear is the same for the two integrals.

The first diagonal block sends \(1\) to \(-1\), so its multiplier
must be \(-1\) modulo \(\pp_E^a\). Removing the upper entry gives
the condition \(v_F(\ell(b))\ge\lceil a/2\rceil\), equivalently
\(b\equiv x\bmod\pp_E^{a-m}\) for some \(x\in F\).
For testing membership use this representative. In the basis
\((S,SH)\) the second block is
\(M_p n(x) M_{Sy}\), \(p=zu/S\). Its last row equals that of
\(M_w\), where
\[
 w=Sy\big(p+x\ell(p)\big)\equiv z\pmod{\pp_E^{a-k}} .
\]
After right division by \(M_w\) the last row is \((0,1)\).
Thus the second block has the required factorization exactly when
\(N_{E/F}(z/w)\in U_F^{\lceil a/2\rceil}\), by its determinant.
The relative diagonal modulo \(\pp_E^n\) is now \((-1,z)\).
Both primitive coefficients vanish unless
\(z\equiv-1\bmod\pp_E^n\), and agree there by their common
central character. This describes the same support in both integrals.

Each retained \(b\)-class modulo \(\pp_E^{a-m}\) has row volume
\(q^{-d}|\det G|^{-1}\). Indeed \(L_y M_S(H)=zu b\) varies in a
coset of \(\pp_E^{a+k-m}\) of coordinate volume \(q^{a-k}\).
The row Jacobian of Lemma~\ref{calcs:C3.12} remains
\(q^{m+r+a}|\det G|\). Each \(z\)-class modulo \(U_E^a\)
has the original \(K_a\) quotient volume by right invariance,
since field multipliers normalize \(K_a\). These classes are
disjoint by the last row, giving volume \(q^{n-a}\) per class
when the original \(U_E^n K_a\) quotient has volume one.
The upper and ordinary phases agree pointwise on these
classes, so no constancy of either phase on a class is required.

For \(k\ge n\) use a shear with \(I_y\ne0\) as above.
The normalized dual inverse column \((-1,y^{-1})\) lies on
the first line modulo \(B^n\), so the true and split Bessel
values agree in both integrals. Thus the compact answer is
the split product.

Put \(\Psi(x)=\psi'_0(S^{-1}x)\) and
\(\Psi_L=\Psi\circ\Tr_{L/E}\). Write \(w_E,w_L\) here for
the centred Tate factors at these characters. In both ranges
the ratio to be matched arithmetically is
\[
 \frac{w_L((\chi\circ N_{L/E})\vartheta)}
 {w_E(\chi)\,w_E(\chi\omega_{\rm rel})}.
\]
Indeed the numerator follows from the common-group comparison
over \(K\) as in Lemma~\ref{calcs:C3.12}. For the denominator
apply the compact formula of Lemma~\ref{calcs:A2.3} twice
over \(F\), where the two test central signs multiply to one.
For \(k\ge n\) one has \(h>2r\). A scalar coefficient
\(A\) of \(\chi\) for \(\Psi\) has valuation \(-m-h\)
and works also for \(\chi\circ N_{L/E}\) by the norm law.
The two twist multipliers are \(\omega_{\rm rel}(A)^{-1}\)
and \(\vartheta(A)^{-1}\), since both lower characters
are trivial on the middle group. Their ratio is
\((-1)^{m+h}\). By unramified quadratic induction
\(w_L(\chi\circ N_{L/E})=(-1)^{m+h}w_E(\chi)^2\):
the conductor ideal of \(\Psi\) is \(\pp_E^{1-m}\), so the
induction constant is one and the unramified twist exponent
is \(m+h\). The displayed ratio is therefore one.

For \(1\le k<n\) choose \(y\) of order \(-k\) with \(\chi(1+x)=\psi'_0(-yx)\) on \(\pp_E^n\), possible by \(2n>h\). Use the finite Bessel and norm identities in the proof of
Proposition~\ref{calcs:C3.18} with \(P=\chi\). They require
\(1\le k<n\) and \(n+k=h+1\). Here the torus and polynomial
are fixed. At \(G=M_t k_0\) with \(t\) a unit, the shear has
phase \(\psi'_0(yt)\), since the error from \(k_0-I\) has
valuation at least \(a-m-h\ge1-m\). The two ordinary laws
cancel and the field labels multiply to
\(\lambda_0(t)(\lambda_0^{-1}\chi)(t)=\chi(t)\).
The translated relative coefficient is \(J(t,-u)\), supported
on \(U_E^k\). The resulting summand
\(\chi(t)\psi'_0(y(t-1))J(t,-u)\) after division by
\(\psi'_0(y)\) descends to \(U_E^k/U_E^n\) by the choice
of \(y\). Inserting the two Bessel formulas gives the respective
sums \((-1)^{n-k}G_L(\vartheta)\) and
\(G_E(1)G_E(\omega_{\rm rel})\) with the same multiplier, by
\(Nw-1-N(w-1)=\Tr(w-1)\) and its split analogue.
The dual integrals agree after removal of the common scalar
and the spectral twists as above. The two nonzero direct sums give the compact ratio to the split product
\begin{equation*}
\fitmath{.987\linewidth}{\frac{G_E(1)G_E(\omega_{\rm rel})}{(-1)^{n-k}G_L(\vartheta)} .}
\end{equation*}
For \(1\le k<n\) put \(A=-Sy\). We can read the same quotient
directly from the Tate sums. First take unitary characters.
On \(U_E^n\) the character of \(\chi\) is
\(1+x\mapsto\Psi(Ax)\), with \(v_E A=-m-h\).
The same identity holds over \(L\) for the norm pullback
since \(2n>h\). In each sum translation by \(1+x\) on
this subgroup at a unit \(t\) gives the phase
\(\Psi(A(t-1)x)\) or its trace version.
Thus only \(U^k\) remains, since \(h+1-n=k\).
Each class modulo \(U^n\) has \(q^k\) lifts modulo
\(U^{h+1}\) over \(E\) and \(q^{2k}\) over \(L\).
With the finite sums just used and \(M=q^{n-k}\) this gives
\[
\begin{aligned}
 w_E(\chi\beta)
   &=\frac{\Psi(A)}{\chi(A)\beta(A)}
       M^{-1/2}\overline{G_E(\beta)}
       &&(\beta=1,\omega_{\rm rel}),\\
 w_L((\chi\circ N_{L/E})\vartheta)
   &=\frac{\Psi(A)^2}{\chi(A)^2\vartheta(A)}
       M^{-1}\overline{G_L(\vartheta)} .
\end{aligned}
\]
Here \(\Psi(A(t-1))=\psi'_0(-y(t-1))\) accounts for the
complex conjugates. The field quotient is
\(\omega_{\rm rel}(A)/\vartheta(A)=(-1)^{m+h}=(-1)^{n-k}\).
Since \(|G_E(\beta)|^2=M\) and \(|G_L(\vartheta)|^2=M^2\)
by the finite autocorrelation, taking the quotient gives
exactly the compact ratio. Unramified variation restores
general characters.

These arguments use the split spectral and finite unit identities proved below independently of the present comparison. Together with the calculation at \(h\le r\), the result throughout \(\chi|_{U_E^a}=1\) is
\begin{equation*}
\fitmath{.987\linewidth}{\begin{aligned}
 \gamma_F(s,\Pi\times B_\chi,\psi_F)
 &=\gamma_F(s,V\otimes T_\chi,\psi_F)\\
 &=q^{\,2(m+r)(1/2-s)}\,\omega_{\rm rel}(S^{-1})
   \chi(S^{-2})\,\gamma_E(s,\pi_{\rm rel}\chi,\psi'_0),\\
 a_F(\Pi\times B_\chi)&=8+2(m+\max(r,h)).
 \end{aligned}}
\end{equation*}
Here \(h=\Sw_E(\chi)\), including \(h=0\) for tame or unramified \(\chi\). Both full Euler factors are one. On the Weil side the strictly local rank-two calculation over \(K\) gives the Tate character \(\vartheta(\chi\circ N_{L/E})\). Its Swan conductor is \(\max(r,h)\): when \(h=r\), its regular residue coefficient at level \(r\) remains regular upon adding a scalar from the norm pullback. Its additive character is \((\psi'_0\circ\Tr_{L/E})(S^{-1}\cdot)\). The two unramified signs \((-1)^{m+r}\) and \((-1)^{r+1}\) cancel. This also verifies the centred factor arithmetically for \(r<h<a\).
\end{proof}

\begin{lemma}[The first different quadratic character and dual cell]\label{calcs:C3.14}
Keep \(1\le r<a\) and write \(E=E_0,\ H=\gamma\).
A shear giving a nonzero direct integral determines the
ordinary character of the test on \(K_a\) when \(h_y\le a+r\).
For \(a\le h_y\le\min(a+r,m-1)\) this character comes
from an odd quadratic type. At the first new height \(h_y=a\), its normalized inverse first column is triangular modulo the critical unit subgroup exactly when \(a\ge2r+1\).
\end{lemma}
\begin{proof}
Write \(K_a=1+\frP_2^a,\ C=U_E^{r+1}K_a\), and \(\Theta_A(1+X)=\psi_F(\tr_F(AX))\). For a shear \(y\ne0\) let \(v=yS\) and \(h_y=r-v_E y\), so \(v_E(v)=-m-h_y\). Here \(h_y\) specifies a valuation even when the test has no field character on \(E\). On the original integration domain \(N_2 C\) the shifted source is \(F_y(G)=W_{\tau_0}(G)\psi_F(\ell(Gv))\), where \(\ell(x_0+x_1H)=x_1\). For \(h_y\le a+r\) its exact right character on \(K_a\) is
\begin{equation*}
\fitmath{.987\linewidth}{F_y(Gk)=\Theta_{A_y}(k)F_y(G),\qquad
 A_y=M_H+v\otimes\ell,\qquad (v\otimes\ell)x=\ell(x)v.}
\end{equation*}
Indeed write \(G=ng_0,\ n\in N_2,\ g_0\in C\). Then \(\ell n=\ell\), and \(g_0-1\) has grade at least \(r+1\). Thus \((g_0-1)(k-1)v\in\pp_E^{a+r+1-m-h_y}\subset\pp_E^{1-m}\). The \(H\)-coefficient of this last ideal lies in \(\pp_F\), since \(m\) is odd. The remaining change of phase is \(\psi_F(\ell((k-1)v))\); the trace of \((v\otimes\ell)(k-1)\) is precisely \(\ell((k-1)v)\).

If \(h_y<a\), already \((k-1)v\in\pp_E^{1-m}\). A nonzero original integral then forces the test to contain \(\Theta_{-H}\): right \(K_a\)-averaging with the source character projects any test vector giving a nonzero integral to a nonzero vector in that eigenspace. This eigenspace is finite-dimensional by admissibility, and \(E^\times K_a\) preserves it. Dividing by the known extended quadratic type leaves an action through \(E^\times/U_E^a\), which has a common eigenvector. Frobenius reciprocity and irreducibility of the quadratic compact induction give exactly one of the presentations \(B_\chi\) treated above. The criterion is invariant under simultaneous conjugation of the subgroup and its character. Thus every nonzero shear for a test outside all these presentations has \(h_y\ge a\). This threshold is sharp for the transformation law: at \(h_y=a\), take \(G=1,\ k=1+M_{xH/v}\) with \(x\in\OO_F^\times\) and \(\psi_F(x)\ne1\). The extra multiplier is \(\psi_F(x)\).

In the range \(a\le h_y\le\min(a+r,m-1)\) the new coefficient specifies an actual quadratic field. Write \(v=\alpha+\beta H\). Its companion and characteristic polynomial are
\begin{equation*}
\fitmath{.987\linewidth}{A_y=\begin{pmatrix}0&-n_H+\alpha\\1&t_H+\beta\end{pmatrix},\qquad
 P_y(T)=T^2-(t_H+\beta)T+(n_H-\alpha).}
\end{equation*}
The operator \(v\otimes\ell\) has grade exactly \(-h_y\), tested on \(H\). It has strictly higher grade than \(M_H\) for \(h_y<m\); consequently \(v_E(A_y x)=v_E(x)-m\) for every nonzero \(x\). Also \(v_F(\varpi^{2a}\alpha)\ge2\) and \(v_F(\varpi^a\beta)\ge1\), so \(\varpi^a A_y\) is Eisenstein. Evaluation of \(1,\varpi^a A_y\) on \(1\) gives \(1,B\); opposite valuation parities identify each ideal of \(E_y=F[A_y]\) with the original chain. In particular \(E_y^\times\) normalizes \(K_a,\Theta_{-A_y}\). Its restriction to \(U_{E_y}^a\) extends to \(E_y^\times\), and the same eigenspace argument shows that a quadratic test with nonzero original integral is induced from this ordinary character and an actual field character on \(E_y^\times\). At the possible endpoint \(h_y=a+r=m\) the transformation law still holds. Extra checking is essential there: \(v=n_H\) gives \(P_y(0)=0\).

Return to \(a\le h_y\le\min(a+r,m-1)\).
The integration subgroup is the same in the two fields,
\(C=U_{E_y}^{r+1}K_a=U_E^{r+1}K_a\).
Indeed send \(t=x_0+x_1H\) to \(\widetilde t=x_0+x_1 A_y\). This carries \(U_E^{r+1}\) bijectively to \(U_{E_y}^{r+1}\) as sets by the identification of the ideal chains. One has \(2v_F(x_1)\ge m+r+1\), so \(\widetilde t-M_t=x_1(v\otimes\ell)\) has grade at least \(m+r+1-h_y\ge a\). Both elements give the same class modulo \(K_a\).

When also \(h_y\le2r+1\), the ordinary integral itself is determined by a character restriction. The function \(\phi_y(g)=\psi_F(\ell((g-1)v))\) is multiplicative on \(C\), since \((g-1)(g'-1)v\) has valuation at least \(2(r+1)-m-h_y\ge1-m\). Let \(\Lambda_y\) be the extended type of the test on \(E_y^\times K_a\) and \(\Lambda_0\) the positive source type on \(E^\times K_a\). We use the associated normalized compact Whittaker vectors with opposite Whittaker characters; their restrictions to \(C\) are their defining characters. The subdiagonal entries \(1,-1\) of the two coefficients verify the Whittaker conditions. Dividing the original integral by \({\rm vol}((N_2\cap C)\backslash C)\) gives \(\psi_F(\ell(v))\) exactly when \(\Lambda_y|_C=(\Lambda_0\phi_y)^{-1}|_C\), and zero otherwise. Since the restrictions on \(K_a\) already agree, this is a test just on \(U_{E_y}^{r+1}\). Explicitly, for \(\widetilde t=x_0+x_1A_y\) corresponding to \(t=x_0+x_1H\), the source value to be inverted is
\(\lambda_0(t)\psi_F\!\left(x_1\ell(H t^{-1}v)+\ell((t-1)v)+x_1\ell(v)^2\right)\): the first summand comes from \(M_t^{-1}\widetilde t-1=x_1M_{t^{-1}}v\otimes\ell\). At the first new valuation \(h_y=a\) the normalized inverse first column is \((-1,y^{-1})\). Its lower entry vanishes modulo \(\pp_E^{r+1}\) exactly when \(a\ge2r+1\). These calculations identify the contributing test character and the first dual cell.
\end{proof}

\begin{lemma}[The product formula for a triangular dual column]\label{calcs:C3.15}
Let \(B'\) be a quadratic supercuspidal containing no common ordinary
character \(\Theta_{-H}\) on \(K_a\). Let \(\sigma_1,\sigma_2\)
be the associated quadratic supercuspidals over \(F\) with
coefficient \(H\) and field characters \(\lambda_0\) and
\(\lambda_0\omega_{\rm rel}\) on \(E^\times\). If a shear giving
a nonzero ordinary integral satisfies \(h_y-r\ge r+1\), then
\[
 \gamma_F(s,\Pi\times B',\psi_F)
 =\gamma_F(s,\sigma_1\times B',\psi_F)
  \gamma_F(s,\sigma_2\times B',\psi_F).
\]
In particular this applies to every such test when \(a\ge2r+1\).
\end{lemma}
\begin{proof}
The two representations \(\sigma_1,\sigma_2\) are distinct up to
unramified twist. We compare the three Rankin--Selberg factors
directly on the linear groups, uniformly in the Swan conductor
of \(B'\).

First, there is a shear with a nonzero original integral. Regard the integrand before Fourier transformation in \(y\) as a locally constant compact density in the row \(\ell G\), obtained by integration over \((N_2\cap C)\backslash C\). The map to bottom rows is open onto its image and has constant local fiber measure, by the usual bottom-row coordinates on \({\rm GL}_2\). On the fiber \(\ell G=\ell\), writing \(G=M_t k\) gives \(t\in U_E^a\): the row \(\ell M_{t-1}=\ell(k^{-1}-1)\) has grade at least \(a\), which for a multiplier forces \(v_E(t-1)\ge a\). Thus \(G=\left(\begin{smallmatrix}d_1&x\\0&1\end{smallmatrix}\right)\in K_a\) and the ordinary source is \(\psi_F(x)\). The Kirillov model of \(B'\) contains a vector whose value here is \(\psi_F(-x)\) times the characteristic function of the compact subgroup of determinants on this fiber. The fiber density at \(\ell\) is positive. Fourier inversion gives the desired \(y\); the threshold proved above gives \(h_y\ge a\).

Let \(R=\OO_E/\pp_E^{r+1}\). The leading digit of \(\omega_{\rm rel}\) at level \(r\) is the trace of the regular element \(\xi\in k_2\setminus k\). It is nonzero since the trace-zero line in \(k_2/k\) is \(k\) in characteristic two. Thus \(1,\omega_{\rm rel}\) give distinct regular split diagonal characters on \(R^\times\). On \({\rm GL}_2(R)\) use \(\Ind_{\mathcal B(R)}^{{\rm GL}_2(R)}(1,\omega_{\rm rel})\), where \(\mathcal B\) is the upper triangular subgroup. Its primitive Whittaker line is one-dimensional: on the affine-line orbit in the projective-line model the upper unipotent acts freely and transitively; on every remaining orbit the last upper-unipotent digit fixes the point and acts trivially on the inducing line. A primitive additive character is nontrivial on that digit. The normalized Bessel coefficient therefore agrees on \(\mathcal B(R)\) with that of the actual cuspidal shell. Indeed unequal diagonal entries conjugate the primitive character to a different character, and equal diagonal entries give the common central character times the prescribed upper-unipotent character.

\proofstep{1}{Spectral identification of the split reference}\hypertarget{proofstep:3009928}{}  Tensor the finite representation with \(\Theta_0\) on \(J^0={\rm GL}_2(\OO_E)(1+\frP^a)\). We give the proof to avoid any assumption about the precise form of a semisimple cover. Write \(n=r+1\le a\), \(\mathfrak R^i=\frP_2^i\), and take \(I\) to be the inverse image of the upper Borel modulo \(B^n\). The character \(\xi\) used on \(I\) is trivial on the block unipotents, with diagonal characters from \(\lambda_0,\lambda_0\omega_{\rm rel}\) and the two ordinary laws. Write \(\xi'\) for the same character with the two labels interchanged. The finite induction is irreducible. Indeed if a second line is transverse to the first, independent diagonal scalings prevent intertwining. Otherwise write its generator as \((1,x)\) with \(0<v_E(x)<n\). The upper unipotent with entry \(z\) and \(zx=B^{n-1}v\) fixes both lines, with eigenvalues \(1,1+B^{n-1}v\) on them since \(zx^2=0\) in the ring. Choose \(v\) detected by \(\omega_{\rm rel}\). This excludes every other Mackey coset.

We use the two projections \(e,e'\) for \(\xi,\xi'\) and
\begin{equation*}
\fitmath{.987\linewidth}{w=\begin{pmatrix}0&1\\1&0\end{pmatrix},\qquad
 s=\begin{pmatrix}0&1\\B^n&0\end{pmatrix},\qquad
 t=ws .}
\end{equation*}
The map \(ewe'\) is invertible between the indicated spaces. On the finite quotient the two characters agree on the diagonal after interchange, so the convolution is nonzero on the double coset, and irreducibility gives inverse up to a scalar via the opposite convolution. The ordinary factor \(\Theta_0\) merely twists this identity.

Also \(e'se\) is invertible. Indeed \(sIs^{-1}\) has upper and lower entries \(\OO_E+\mathfrak R^{a-n},\pp_E^n+\mathfrak R^{a+n}\), respectively, and its transported character agrees with \(\xi'\) on the intersection by triangular factorization. In \(e'ses^{-1}e'\) average the upper entries \(X\in\mathfrak R^{a-n}\) modulo \(\pp_E^{a-n}+\mathfrak R^a\). Conjugating the lower unipotent of entry \(Y\in\mathfrak R^a\) changes the character by
\(\psi_F(\tr_F(H(XY-YX)))\). All the changes are ordinary since \(a-n\ge0\), including \(XYX\). Hence only \([H,X]\in\mathfrak R^{1-a}\) survives. This is exactly the zero coset. Indeed \([B,X]\in\mathfrak R^{a+1}\), so subtract the multiplier by \(X(1)\). The difference kills \(1\) and sends \(B\) to grade at least \(a+1\), which gives grade \(a\) on the entire chain. The same argument with \(e,e'\) interchanged and \(s^2=B^nI_2\) gives the reverse identity.

Triangular factorization now gives \(ete=ewe'se\), since the lower factor passes through \(w\), the upper through \(s\), and the middle characters agree. Iteration gives \((ete)^l=et^le\) for \(l\ge1\), by contraction as in the finite Steinberg calculation. Thus the block Jacquet map is injective on the \(\xi\)-space by upper averaging. The two diagonal compact types force unramified twists of \(\sigma_1,\sigma_2\) in that order. They are inertially distinct since \(\omega_{\rm rel}\) is nontrivial on \(U_E^r\) and the ordinary quadratic intertwining group is \(E^\times K_a\). Frobenius reciprocity and the geometric lemma give the two-block cuspidal support, with the indicated ordered compact type occurring just once in the Jacquet module. On it \(cI_2\) acts by the product of the two field labels with their unramified twists, since the block modulus is one. This determines its action by injection on the \(\xi\)-space and on the entire \(J^0\)-type, since \(cI_2\) preserves \(\Theta_0\) and centralizes the finite quotient. This argument works for both triangular and nontriangular dual columns.

With \(v=Sy,\ c=v^{-1}\), the normalized dual inverse first column is \((-1,y^{-1})\). The inequality \(v_E(y^{-1})=h_y-r\ge r+1\) forces the normalized relative matrix into \(\mathcal B(R)\). Indeed the physical upper unipotent fixes the first basis vector, and the discarded grade-\(a\) perturbation vanishes modulo \(\pp_E^{r+1}\). Thus the genuine and reference Bessel values agree at every contributing normalized point. The original integral has the same Borel agreement and determinant degree zero. We use the same integral for each \(\sigma_i\times B'\) via the Schwartz function on rows \(\ell M_t\) given by \({\bf1}_{U_E^{r+1}}(t)\psi_F(\ell(tv))\). Its restrictions to the true quadratic supports reproduce the shifted integral, since both field labels agree on \(U_E^{r+1}\). The additive Fourier box in the dual column is \(-v+\pp_E^{-m-r}\). Each nonzero element in the box has valuation \(-d\), \(d=-v_E(v)=m+h_y\). The rank-two inverse column forces determinant degree \(d\) for each \(\sigma_i\times B'\). The quartic degree is \(2d\); all the Euler factors are one.

Use pointwise Whittaker inversion with the compact projector
and fixed-degree support bounds of Lemma~\ref{calcs:C3.6}.
The finite split type is irreducible and generated by its
\(\xi\)-line. In particular the primitive Whittaker vector is
a finite linear combination of \(J^0\)-translates of an
\(e\)-vector. The action computed on that line therefore applies
to the projected Fourier vectors. In
\(\sigma_1[z_1]\times\sigma_2[z_2]\) each rank-two pair acquires
\(z_i^d\), and the product has degree \(2d\). Translation by
\(c^{-1}I_2\) in the dual divides by
\(\lambda_0(c)^2\omega_{\rm rel}(c)(z_1z_2)^d\).
Its untwisted part is the genuine scalar at \(cI_2\). Thus the
spectral powers cancel and the common nonzero original integral
gives the stated product, with the same functional-equation sign
in both quartic integrals.

The same coefficient comparison holds with the further right
factor \(n_-(-y^{-1})\), since it commutes with \(cI_2\) and
only conjugates the open stabilizer. In particular for the
common-field tests of Lemma~\ref{calcs:C3.13} the two pair degrees
are \(d=m+h\) by the common-group calculation there. In that
application the dual coefficients agree after the lower
translation, while the original coefficients retain their
respective finite sums.
\end{proof}

\subsection{The comparison away from the closest test and the inverse}

\begin{lemma}[Unramified comparison of different ordinary characters]\label{calcs:C3.16}
For a shear giving a nonzero direct integral with \(\max(a,2r+1)\le h_y<m\), the compact and arithmetic quadratic-test factors agree, with Artin conductor \(8+2(m+h_y)\). The comparison imposes no restriction on the absolute ramification index or on primitivity of the quadratic inputs.
\end{lemma}
\begin{proof}
Take such a shear and put \(h=h_y\). Put \(b=\lfloor h/2\rfloor+1,\ j=h+1-b=\lceil h/2\rceil\). Thus \(r+1\le b\le a,\ j\ge r+1,\ 2b>h,\ h\le a+b-1\). Subdivide \(C=U_E^{r+1}K_a\) into right cosets \(C_bM_{t_0}\) of \(C_b=U_E^bK_a\), \(t_0\in U_E^{r+1}\). On a coset contributing nontrivially, absorb \(M_{t_0}\) into the test vector and replace \(v=Sy\) by \(v'=t_0v\). Both \(\omega_{\rm rel}\) and \(\vartheta\) are trivial at \(t_0\).

The preceding ordinary-character proof applies with \(b\) in place of \(r+1\). Indeed \(a+b-h\ge1\) controls the error pairing inside \(K_a\), while \(2b-h\ge1\) makes \(\phi_{v'}(g)=\psi_F(\ell((g-1)v'))\) multiplicative on \(C_b\). The new coefficient \(A=M_H+v'\otimes\ell\) has the ramified quadratic field \(E'=F[A]\) because \(h<m\), and \(C_b=U_{E'}^bK_a\): the grade of the difference between the two unit multipliers is at least \(m+b-h\ge a\). Averaging on \(C_b\) gives the test character \((\Lambda_0\phi_{v'})^{-1}\) there. Its eigenspace is stable under \(E'^\times\) inside the ordinary eigenspace: modulo the scalar action on \(K_a\) the extension is an abelian action of \(E'^\times/U_{E'}^a\). One may consequently take its inducing field character and the compact Whittaker vector on \(E'^\times K_a\). The original integral on the smaller box is nonzero with that vector.

The same \(v'\in E\) gives a nonzero integral for the restricted quadratic types over the unramified quadratic field \(K\). Write \(L'=E'K,\ L=EK\), and put \(C_{b,K}=U_L^bK_{a,K}=U_{L'}^bK_{a,K}\). The previously proved local unramified restriction for odd quadratic types gives the norm pullback of each field character on units, also for primitive parameters. To see compatibility on the whole group, take \(t\in U_L^b\), choose \(\widetilde t\in U_{L'}^b\) so \(u=t\widetilde t^{-1}\in K_{a,K}\), and let \(\sigma\) be the unramified involution. The correction between the two norms is
\begin{equation*}
\fitmath{.987\linewidth}{(t t^\sigma)(\widetilde t\widetilde t^\sigma)^{-1}
   =u\,(\widetilde t\,u^\sigma\widetilde t^{-1})\in K_a .}
\end{equation*}
For the test coefficient \(-A\), the trace of the increment on the right equals \(\Tr_{K/F}\tr_K(-A(u-1))\) modulo \(\pp_F\). Conjugation by \(\widetilde t\) commutes with \(A\); the product of the two increments has grade \(2a\), and multiplying by \(A\) leaves grade \(2a-m=1\). This proves that the full test character on \(t\) is its \(F\)-character on \(tt^\sigma\). The corresponding source assertion follows directly from the norm on its own torus. Also \(\phi_{v',K}(t)=\phi_{v',F}(tt^\sigma)\), since the cross term after applying \(\ell\) has valuation killed by the additive character when \(2b>h\). On \(K_{a,K}\) the matching follows by extension of the trace pairing for the coefficients \(H,v'\otimes\ell,-A\). These two subgroups generate \(C_{b,K}\). The field and ordinary contributions thus cancel in the original integrals over both fields.

In the rank-two functional equations the smaller row box has Fourier support \(-v'+\pp_E^{1-m-b}\); over \(K\) replace \(E\) by \(L\). For the type with inducing field \(E\) the dual variable is \(\left(k^{-1}t^{-1}e_1\right)^t\) at \(nM_tk\). Since \(e_1\) represents \(1\) and \(k\in K_a\) preserves every ideal up to a relative error of grade \(a\ge j\), every contributing \(t\) lies in \(zU_E^j\), where \(z=-(v')^{-1}\in E^\times\). The same \(z\) works over \(K\). Its valuation is \(d=m+h\). When the source field character is multiplied by one trivial on \(U^{r+1}\), the original integral is unchanged and the dual integral is multiplied by that character at \(z\). This uses the actual Whittaker value on the inducing group. The test supplies the possible central sign in the equal-rank functional equation, so it cancels in this ratio.

Let \(Y=T_1\otimes T_{B'}\), where \(T_1\) is the locally constructed parameter of \(\sigma_1\), and use \(w\) for the centred factor. The signed quadratic theorem over \(K\), proved in the section on equal odd Swan conductors, gives
\(w_K(R\otimes T_{B'}|_{W_K})=\vartheta(z)\,w_K(Y|_{W_K}).\)
The squared quadratic theorem over \(F\) gives \(w_F(Y)^2=w_F(\sigma_1\times B')^2\), with conductor \(4+d\). By induction in degree zero for local constants over the unramified quadratic extension, \(w_K(Y|_{W_K})=(-1)^d w_F(Y)^2\). The relative determinant identity gives \(\vartheta(z)=(-1)^d\omega_{\rm rel}(z)\). Finally \(w_F(\sigma_2\times B')=\omega_{\rm rel}(z)w_F(\sigma_1\times B')\) by the same \(F\)-box. The fourth power of the \(K/F\) induction constant in \(V\otimes T_{B'}\) is one. The product formula therefore proves the signed arithmetic equality
\begin{equation*}
\fitmath{.987\linewidth}{\gamma_F(s,\Pi\times B',\psi_F)=\gamma_F(s,V\otimes T_{B'},\psi_F),
 \qquad a_F=8+2(m+h).}
\end{equation*}
This includes all \(\max(a,2r+1)\le h<m\), with no restriction on the absolute ramification index or on whether either quadratic input is primitive.
\end{proof}

\begin{lemma}[Quadratic tests above the ordinary range]\label{calcs:C3.17}
For a test outside the common ordinary character, the shear height is determined by the rank-two pair conductor. Every remaining test with \(h_y\ge m\) has the full signed arithmetic factor, including the unramified quadratic induction tests.
\end{lemma}
\begin{proof}
For a test outside the common ordinary character, \(h_y\) is intrinsic: the equal-rank row box for \(\sigma_1\times B'\) has exactly one determinant degree \(d=m+h_y\) as soon as \(h_y>r\). This follows from \(-v+\pp_E^{-m-r}\) before using the triangular-column condition. Thus \(h_y=a_F(\sigma_1\times B')-4-m\). Since \(m=2a-1\ge2r+1\), every test with \(h_y\ge m\) satisfies the compact product formula. The following argument identifies its Weil factor in all cases.

First suppose the minimal field of the test is ramified. Write \(x,y\) for the two coefficients, in the source field \(E\) and test field \(D'\), after any redistribution of a scalar twist, and put \(z=N_{D'/F}(x+y)^{-1}\in E^\times\). Here the norm is the determinant of the \(D'\)-factor after extension of scalars to \(E\), including when the tensor product splits. The earlier equal-rank formulas show that replacing \(\lambda_0\) by \(\lambda_0\omega_{\rm rel}\) changes the centred factor by precisely \(\omega_{\rm rel}(z)\). Over \(K\), replacing the locally restricted \(\sigma_1\) label by the \(R\)-label changes the factor by \(\vartheta(z)\). The polynomial expression for \(z\) is identical after the unramified extension. The individual cases can be checked directly as follows.

\noindent\(\bullet\)\enspace At unequal half-integral minimal depths put any smaller scalar twist on the higher input. The two norm endpoints in the centred-factor formula are \(N_{D'/F}(x+y)\) and \(N_{E/F}(x+y)\). The first occurs in the denominator of the source character, and the second and the additive numerator are independent of its field label. The exponent \(d\) is twice the larger odd Swan.

\noindent\(\bullet\)\enspace At equal half-integral minimal depths a scalar of smaller depth preserves both odd-minimal presentations. We use \(j_0=v_{E}(M+lX)\) in the two-companion notation of the signed quadratic calculation. The single-coset case \(j_0=2\) has \(d=4a-2=2m\), with exactly the same norm factor. For \(3\le j_0\le a+1\), one has \(d=4a-j_0<2m\); for \(j_0\ge a+2\) the ordinary characters are in the common group already treated.

\noindent\(\bullet\)\enspace An integral scalar depth \(c\) greater than both minimal half-integral depths can be put on the test \(Q\). Divide the factor by \(w_F(Q)^2\) and use the relative norm formula in the section on unequal depths. The source character again occurs only at \(N_{D'/F}(x+y)\) in the denominator. The other endpoint is in the test field and its contribution, including the even middle term, is unchanged. Here \(d=4c\). An integral scalar depth cannot equal a half-integral one.

In these cases \(v_E(z)=d\) is even. The relative determinant identity gives \(\vartheta(z)=\omega_{\rm rel}(z)\). In fact Proposition~\ref{calc:303b} applies over both
fields to the unequal minima, the dominant scalar and
the equal-minimum case of distance two just listed.
Only its square is needed over \(F\). Together with
\(w_K((T_1\otimes T_{B'})|_{W_K})=(-1)^d w_F(T_1\otimes T_{B'})^2\)
this gives exactly the compact product. This covers primitive tests by the local rank-two results above.

For a test with unramified inducing field \(K\), write \(T_{B'}=\Ind_{W_K}^{W_F}\eta\). This includes every scalar twist and regular depth-zero test in this family. With \(c\) a coefficient for \(\eta\), set \(x=H+c\in L\), \(U=N_{L/E}x\), and take \(c^\sigma\) for the coefficient of \(\eta^\sigma\). At depth zero use conjugate integral cyclic lifts. The two standard scalar factors over \(K\) for \(R\eta,R\eta^\sigma\) change, relative to \(T_1|_{W_K}\), by \(\vartheta(x)^{-1}\vartheta(x^\sigma)^{-1}=\vartheta(U)^{-1}\). This follows in both ranges from the ordinary and scalar-dominant formulas for a quadratic source; the contribution of the higher scalar is independent of its field label. Since \(v_E(U)=2v_L(x)\), this equals \(\omega_{\rm rel}(U)^{-1}\). The proved signed ground-field formula for \(\sigma_i\times B'\) has exactly this ratio: its only source field label is evaluated at \(U\) in the denominator, also after division by \(w_F(B')^2\) in the upper range. The two baseline \(K\)-factors for \(T_1|_{W_K}\) agree by conjugation, and quadratic induction identifies either one with the signed factor for \(\sigma_1\times B'\). Mackey's formula and the fourth power of the unramified induction constant recover the required full factor. The rank-two exponent is \(2m\) or \(4\Sw_K(\eta)\) in the lower and upper ranges, respectively.
\end{proof}

\begin{proposition}[Comparison on the nontriangular cells]\label{calcs:C3.18}
For a nontriangular cell with \(h_y=r+k\ge a\) and \(1\le k<r+1\), the compact and arithmetic quadratic-test factors agree with their full signs, including \(2k\ge r+1\). Together with the triangular-cell comparisons, this gives all rank-two local factors for the genuine quartic family with \(1\le r<a\).
\end{proposition}
\begin{proof}
Assume \(h=h_y=r+k\ge a,\ 1\le k<n=r+1\). The proof includes \(2k\ge n\) and \(k=n-1\). We record the full sign calculation since it also applies to nonmaximizing tests with \(r\ge a\).

\proofstep{1}{A common norm identity for the unit sums}\hypertarget{proofstep:3026325}{}  Let \(E\) be any local field with residue field of size \(q\), \(L/E\) unramified quadratic, \(1\le k<n\), and \(\Psi\) additive of conductor ideal \(\pp_E^{n+k}\). Suppose \(P\) is a character on \(U_E^k\) with \(P(1+x)=\Psi(-x)\) on \(\pp_E^n\). Put \(F(t)=P(t)\Psi(t-1)\) on \(U_E^k/U_E^n\), and \(F_L(t)=P(Nt)\Psi(\Tr(t-1))\) on its unramified counterpart. Then
\begin{equation*}
\fitmath{.987\linewidth}{\sum F_L=(-1)^{n-k}\left(\sum F\right)^2.}
\end{equation*}
To prove it let \(R=\lceil(n+k)/2\rceil,\ p=n+k-R\). On \(U_E^R\) the character is \(\Psi(-t_*x)\) at \(1+x\) for some \(t_*\in U_E^k\). Indeed the restriction kills \(U^{2R}\) and the prescribed coefficient on \(U^n\) gives \(t_*\equiv1\bmod\pp^k\). Above \(L\) the same coefficient works by \(2R\ge n+k\). Average \(U^R/U^n\) to restrict the variables to \(t_* U^p\) on both sides. Changing variables by \(t_*\) gives constants \(F(t_*)\) and \(F(t_*)^2\). Each residual summand is constant modulo \(U^R\), and the counting factors upstairs are the squares of those downstairs. If \(R=p\) this finishes the proof. Otherwise write \(t=t_*(1+\pi_E^p x)\). The remaining finite summand \(Q\) has
\begin{equation*}
\fitmath{.987\linewidth}{Q(x+y)=Q(x)Q(y)\Psi(t_*\pi_E^{2p}xy),\qquad
 Q_L(z)=Q(\Tr z)\Psi(-t_*\pi_E^{2p}Nz).}
\end{equation*}
Indeed \(2p=n+k-1\ge n\) and \(3p\ge n+k\). The pairing here is a nontrivial residue character applied to the product. In the square of the residue sum the same formula holds on the split quadratic algebra. For each residue trace and norm the numbers of elements in the split and nonsplit algebras add to two, by the two roots of the specified monic quadratic, counting one in each algebra for a double root. Summing at fixed trace over all norms makes the combined sum zero. This proves the minus sign in odd length. The argument also works in equal characteristic and uses no local-field correspondence or choice of character extension.

\proofstep{2}{Direct and dual physical integrals}\hypertarget{proofstep:3028383}{}  Put \(e=n-k,\ u=y^{-1},\ S_E=U_E^k/U_E^n,\ S_L=U_L^k/U_L^n,\ M=|S_E|=q^e\), and keep \(\psi'=\psi'_0\). Thus \(v_E(u)=k\). We use the group law even when \(2k<n\).

A nonzero original integral produces the altered field \(E'=F[M_H+v\otimes\ell_H]\) and a genuine test line matching the source on \(C_n=U_E^nK_a\), with \(v=Sy\): \(h<m,\ h\le a+n-1,\ 2n>h\). The two field descriptions remain equal on \(C_k=U_E^kK_a=U_{E'}^kK_a\), since \(m+k-h=m-r\ge a\). Let \(P\) be the product of the two actual base quadratic type characters restricted to \(U_E^k\). On \(U_E^n\) one has \(P(t)=\psi'(-y(t-1))\). On \(U_L^k\) the product of the unramified lifts is \(P\circ N_{L/E}\), by the two-torus norm identity above; its cross term in the ordinary group has grade \(2a\). The original integration over \(K_a\) cancels the ordinary characters throughout \(C_k\), since \(a+k-h=a-r\ge1\).

For a character \(\chi\) of \(E^\times\) trivial on \(U_E^n\) and an analogous character \(\eta\) of \(L^\times\), set
\begin{equation*}
\fitmath{.987\linewidth}{G_E(\chi)=\sum_{t\in S_E} P(t)\chi(t)\psi'(y(t-1)),\qquad
 G_L(\eta)=\sum_{w\in S_L} P(Nw)\eta(w)\psi'(y\,\Tr(w-1)).}
\end{equation*}
The expressions descend to the indicated quotient groups: the shear cross term with \(U^n\) has grade \(k+n=h+1\). Each sum is nonzero. Indeed the autocorrelation of the summand without \(\chi\), translated multiplicatively by \(t_0\), is proportional to the sum over \(U_E^k/U_E^n\) of \(\psi'(y(t-1)(t_0-1))\). In the additive coordinate \(t-1\) this sum vanishes unless \(t_0=1\) in \(S_E\). This gives \(|G_E(\chi)|^2=M\), and the identical trace calculation gives \(|G_L(\eta)|^2=M^2\) after unitary normalization. This step uses no additive identification of the group law.

\proofstep{3}{The elliptic and split coefficients}\hypertarget{proofstep:3030200}{}  For the present \(u'\) of valuation \(k\), write \(J(x,u')\) for the normalized finite Bessel coefficient at \(\diag(x,1)n_-(u')\), \(n_-(b)=\left(\begin{smallmatrix}1&0\\b&1\end{smallmatrix}\right)\). It is zero unless \(x\in S_E\), by commuting upper unipotents of grade \(e\) past \(n_-(u')\). For \(x\in S_E\), the exact formulas in counting measure are
\begin{equation*}
\fitmath{.987\linewidth}{\begin{aligned}
 J_{\rm ell}(x,u')&=\frac{(-1)^e}{M}
   \sum_{\substack{w\in S_L\\Nw=x}}
    \vartheta(w)\,\psi'\!\left(\frac{N(w-1)}{u'}\right),\\
 J_{\rm spl}(x,u')&=\frac1M
   \sum_{\substack{w_1,w_2\in S_E\\ w_1w_2=x}}
     \omega_{\rm rel}(w_1)\,
        \psi'\!\left(\frac{(w_1-1)(w_2-1)}{u'}\right).
 \end{aligned}}
\end{equation*}
In the split induction, the primitive vector on the open projective-line orbit has value \(\psi'(s)\) at \(w_2n(s)\). At the indicated matrix the new affine coordinate is \(s/(x+u's)\) and the inducing diagonal entries are \(x/(x+u's),x+u's\). Averaging gives the split formula on putting \(w_1=x+u's,\ w_2=x/w_1\); the fiber of this substitution has constant cardinality. This proof includes the deeper unit classes and \(q=2\).

Here is a verification of the elliptic formula using only the relative rank-two scalar correspondence. In the Kirillov model the primitive compact vector restricts to \({\bf1}_{U_E^n}\); its unit translates span all functions on \((\OO_E/B^n)^\times\), whose cardinality equals the compact-shell dimension \((q-1)q^{n-1}\). The finite Weyl transform on this space has multiplicative kernel
\begin{equation*}
\fitmath{.987\linewidth}{\begin{aligned}j(s)=(-1)^n q^{-n}\!
   \sum_{\substack{z\in(\OO_L/B^n)^\times\\Nz=-s}}
          \vartheta(z)^{-1}\psi'(\Tr z),\qquad
 (Wf)(x)=\omega_{\rm rel}(x)\sum_t j(xt) f(t).\end{aligned}}
\end{equation*}
Indeed on the vector \(\chi\,{\bf1}_{\OO_E^\times}\), the scalar functional equation gives the coefficient \(\chi(-1)w_E(\pi_{\rm rel}\chi^{-1},\psi')\) of \(\omega_{\rm rel}\chi^{-1}\). Unramified quadratic induction and the one Tate Gauss shell give precisely the Mellin transform of \(j\). The conductor stays \(n\) over \(L\), since the highest digit of \(\vartheta\) is nonscalar and the scalar twist changes it by a residue-field scalar. These identities determine \(W\) on the entire unit function space.

Apply \(Wn(u')W\) at \(x\) to the delta function of the unit class one. Write the two norm-fiber variables as \(w\bar z,z\), with \(Nw=x\). The weight is \(\omega_{\rm rel}(-x)\vartheta(w)^{-1}=\vartheta(-\bar w)\). The phase in \(z\) is
\(\psi'(\Tr((1+\bar w)z)-u'Nz).\)
\proofstep{4}{Vanishing of the added nonunit terms}\hypertarget{proofstep:3032909}{} Extend the sum over \(z\) to the whole ring.  For every nonunit \(z\), multiplication of \(w\) by a last-digit norm-one element preserves both the norm and this phase. The weight changes by a nontrivial character of that subgroup because the highest residue coefficient of \(\vartheta\) is nonscalar. Hence the added terms sum to zero. This removes any condition that the centre of the square be a unit, including at \(e=1\).

Translation of \(z\) by \(B^e\) times an arbitrary element now forces \(1+w\equiv0\bmod B^k\). Complete the norm square at \((1+w)/u'\). The remaining constant phase is \(\psi'(N(1+w)/u')\). The full norm sum on \(e\) digits is \((-1)^e q^e\). At length one the norm fibers have sizes \(1,q+1\), and at larger lengths summing the last digit forces the first digit to vanish, reducing length by two with multiplier \(q^2\). The \(k\) unused digits give \(q^{2k}\), so the two Weyl normalizations leave \(q^{-2n+2k}(-1)^e q^e=(-1)^e/M\). Put \(v=-\bar w\) to obtain the displayed elliptic formula with its character, for every \(1\le k<n\).

\proofstep{5}{Triangularization of the dual row by translation}\hypertarget{proofstep:3033997}{}  In both compact coefficients replace the right primitive vector by its translate under \(n_-(-u)\), keeping the left Whittaker functional. Then apply the physical shear \(R_y\) to this new vector. Indeed before the last translation the physical inverse first
column is \((-yS,S)\), independently of the row. Removing the
right scalar \(cI_2\) makes it \((-1,u)\). The left physical
upper group fixes the first vector. Thus on support the compact
relative matrix \(g\) satisfies
\(g^{-1}e_1=(-1,u)^t\bmod B^n\), since the ordinary error
has grade at least \(a\ge n\). The new matrix \(g n_-(-u)\)
has inverse first column \((-1,0)^t\) at this precision, so is
upper triangular. Conversely the right translation is inside
the compact group, so this support test applies in both directions.
On an upper triangular matrix both Bessel values vanish unless
the two diagonal entries coincide modulo \(B^n\), by covariance
under every upper translation and primitivity of \(\psi'\).
If they coincide, the common central and upper characters give
the same value. All changes are on the right inside \(J^0\), so the ordinary support and normalization by \(c=(Sy)^{-1}\) are unchanged. The proper Levi functional-equation argument applies at the same two determinant degrees.

In the original integral the lower translation is in \(J^0\),
so the support before taking the relative coefficient is
unchanged. The fixed last row gives lattice translation zero.
Modulo \(N_2\) the first diagonal block is therefore
\(G=M_t k_0\), \(t\in\OO_E^\times,\ k_0\in K_a\):
after removal of the upper unipotent the matrix is upper
block triangular and is an integral \(E\)-matrix modulo
grade \(a\), with invertible diagonal. Moving the upper
shear to the left gives \(\psi_F(\ell(Gv))\).
Conjugating \(\diag(k_0,I)\) by the lower translation
preserves the ordinary character, so the remaining relative
coefficient is \(J(t,-u)\), zero unless \(t\in U_E^k\).

On this last set the full test character is available on
\(C_k\), even though \(E'\) can differ from \(E\).
In the phase we have
\[
 \ell(Gv)=\ell(tv)+\ell((k_0-I)v)
                  +\ell((t-1)(k_0-I)v).
\]
The final argument of \(\ell\) has valuation at least
\(a+k-m-h\ge1-m\). The middle term cancels exactly the
difference of the ordinary laws at \(M_H\) and
\(M_H+v\otimes\ell\). The first term gives \(\psi'(yt)\).
Each class modulo \(U_E^n\) has the same quotient measure
by right translation. Indeed on the last row multiplication
is injective modulo grade \(a\) in the sense used in
Lemma~\ref{calcs:C3.15}, and \(a\ge n\).
Apart from this volume and the common value \(\psi'(y)\)
the two integrals are sums of
\(P(t)\psi'(y(t-1))J(t,-u)\) over \(S_E\).
Substituting the two formulas gives, with the very same constant \(C\ne0\),
\begin{equation*}
\fitmath{.987\linewidth}{I_{\rm ell}=C\,(-1)^eG_L(\vartheta),\qquad
 I_{\rm spl}=C\,G_E(1)G_E(\omega_{\rm rel}).}
\end{equation*}
For the first use \(Nw-1-N(w-1)=\Tr(w-1)\). For the second use \(w_1w_2-1-(w_1-1)(w_2-1)=(w_1-1)+(w_2-1)\). The two duals agree, so \(I_{\rm spl}/I_{\rm ell}\) is the ratio of the compact quartic gamma factor to the compact split product.

For the arithmetic comparison use the rank-two row test on
\(\ell M_t\), \(t\in U_E^k\), with phase \(\psi_F(\ell(tv))\),
and its trace lift on \(U_L^k\). The direct integrals for
the two source labels over \(F\) are proportional to
\(G_E(1),G_E(\omega_{\rm rel})\) by the same calculation
without the relative coefficient. Over \(K\) the sums are
\(G_L(1),G_L(\vartheta)\) by the norm identity on \(C_k\).
In each comparison the proportionality factor is common.
The Fourier box is \(-v+\pp_E^{1-m-k}\) and likewise over \(L\).
The inverse column of \(nM_t k_0\) has relative error of grade
at least \(a\), so on the dual support
\[
  t\in z_0 U_E^n,\qquad z_0=-v^{-1},\qquad
  v_E(z_0)=m+h,\quad h+1-k=n\le a .
\]
This also holds with \(L\) in place of \(E\). Multiplying the
source label by \(\omega_{\rm rel}\) therefore multiplies
the dual by \(\omega_{\rm rel}(z_0)\), and over \(K\)
the multiplier is \(\vartheta(z_0)\). The test central signs
cancel in each quotient. Let \(Y=T_1\otimes T_{B'}\) as
in Lemma~\ref{calcs:C3.16}. We have equal odd Swans and
are outside the tame dual orbit by the different ordinary
character. Thus Proposition~\ref{calcs:A2.5} gives the square
over \(F\), and Proposition~\ref{calcs:A2.4} the signed
comparisons over \(K\). In dividing the arithmetic quartic
factor by the compact split product the sign in
\(w_K(Y|_{W_K})=(-1)^{m+h}w_F(Y)^2\) cancels
\(\vartheta(z_0)/\omega_{\rm rel}(z_0)=(-1)^{m+h}\).
The ratio is therefore
\begin{equation*}
\fitmath{.987\linewidth}{\frac{G_L(1)\,G_E(\omega_{\rm rel})}{G_E(1)\,G_L(\vartheta)} .}
\end{equation*}
Finally \(G_L(1)=(-1)^eG_E(1)^2\) by the common norm identity at \(\Psi(x)=\psi'(yx)\), of conductor ideal \(B^{n+k}\). Thus the ratios agree with their signs. The required support inequalities are \(h<m,\ h\le a+n-1,\ 2n>h,\ m+k-h=m-r\ge a,\ a+k-h=a-r\ge1\). They hold through \(k=n-1\) by \(r<a,\ h=r+k\). The determinant degrees give equality for all \(s\).

\proofstep{6}{Additive norm sums for \(2k\ge n\)}\hypertarget{proofstep:3036583}{} Suppose \(2k\ge n\).  Put \(A=\OO_E/B^e,\ A_2=\OO_L/B^e,\ \Psi_e(x)=\psi_0(B^{1-e}x),\ \kappa=B^k y\bmod B^e\). Write \(\vartheta(1+B^kx)=\Psi_e(\Tr(\beta x))\). In additive coordinates on the two groups the summands without \(\omega_{\rm rel},\vartheta\) satisfy \(Q_F(x+x')=Q_F(x)Q_F(x')\Psi_e(\kappa xx')\) and \(Q_K(x)=Q_F(\Tr x)\Psi_e(-\kappa Nx)\), directly by multiplication and the norm. Translation by \(\Tr(\beta)/\kappa\) and \(\beta/\kappa\) gives
\begin{equation*}
\fitmath{.987\linewidth}{\frac{I_{\rm spl}}{I_{\rm ell}}
      =\frac{Q_K(\beta/\kappa)}{Q_F(\Tr(\beta)/\kappa)}
      =\Psi_e(-N(\beta)/\kappa).}
\end{equation*}
This recovers the separate calculation for the first nontriangular cells, with the negative sign even when \(2\ne0\) in \(A\).

\proofstep{7}{Full comparison for the quartic field family}\hypertarget{proofstep:3037449}{}  For every \(1\le r<a\), the candidate \(V\) and the source \(\Pi\) have the same central character, standard factors and full Rankin--Selberg factors against every quadratic supercuspidal. Indeed a test with different ordinary character has \(h_y\ge a\); the triangular calculation, the trace and norm computation on an additive quotient, and the unit-quotient calculation together handle all \(h_y\). None of the proofs restricts the absolute ramification index, the residue degree or primitivity of the rank-two test. Local multiplicativity supplies the remaining generic tests of rank two. The local converse theorem identifies \(\Pi\) for the prescribed parameter. The inverse description below gives the correspondence on this entire parameter family. See \cite[Theorem~1.3]{JL}.
\end{proof}

\begin{proposition}[The inverse below the critical boundary]\label{calcs:C3.19}
Let \(V=\Ind_{W_K}^{W_F}R\), with \(K/F\) unramified quadratic. Suppose the rank-two type of \(R\) has a ramified quadratic approximation \(E/F\) and field label \(\delta_L(\lambda_0\circ N_{L/E})\vartheta\) on \(L=EK\), where \(\lambda_0\) has the prescribed ordinary character and
\[
 \Sw(\vartheta/\vartheta^\sigma)
 =\Sw(\vartheta)=r,\qquad 0<r<a.
\]
Then the relative rank-two construction gives the inverse quartic compact type. This defines a bijection on precisely this parameter family and the corresponding compact source class.
\end{proposition}
\begin{proof}
There is a description of the range using only rank two. Let \(K/F\) be unramified quadratic and \(V=\Ind_{W_K}^{W_F}R\). Suppose the local rank-two type of \(R\) has the ordinary coefficient \(H=\varpi^{-a}B\) with \(E=F[B]\) ramified quadratic, \(L=EK\), and the full field label \(\delta_L(\lambda_0\circ N_{L/E})\vartheta\) on \(L^\times\). Here \(\delta_L\) is the unramified sign, \(\lambda_0\) has the required ordinary character on \(U_E^a\), and \(\Sw(\vartheta/\vartheta^\sigma)=\Sw(\vartheta)=r\), with \(0<r<a\) and \(\sigma\) generating \(\Gal(L/E)\). The last equality requires the highest character digit itself to be nonscalar. A regular tame character times a higher scalar norm pullback need not satisfy it. All field and corestriction data in this criterion are rank-two data.

Construct the relative \(\pi_{\rm rel}\) over \(E\) from \(\Ind_{W_L}^{W_E}\vartheta\) by the local rank-two correspondence. Let \(\rho\) be its compact inducing shell on \(E^\times{\rm GL}_2(\OO_E)\). On \(J=E^\times{\rm GL}_2(\OO_E)(1+\frP^a)\) form \(\Theta_0\rho\) as above. Its compact induction to \({\rm GL}_4(F)\) is irreducible supercuspidal. Indeed \(\rho\) kills \(1+B^aM_2(\OO_E)\), since \(a>r\). On this intersection \(\lambda_0(\det_E)\) is exactly the ordinary trace character; its quadratic determinant term has grade at least \(2a\), which remains positive after multiplication by \(H\). The intertwining of the ordinary character on \(1+\frP^a\) is contained in \((1+\frP^a){\rm GL}_2(E)(1+\frP^a)\) by the minimal-stratum intertwining theorem. Restricting an intertwiner in \({\rm GL}_2(E)\) to the two relative shells cancels the determinant character and gives an intertwiner of \(\rho\), which belongs to its inducing group. Thus the compact-mod-centre type has intertwining exactly \(J\).

For clarity this construction has a genuine quartic defining field. Put \(b_0=\lfloor r/2\rfloor+1\) and choose the full relative coefficient \(\zeta\in L\) linearizing the relative torus character on \(U_L^{b_0}\) for the trace character \(\psi_0\). Its highest residue is regular. For the quadratic polynomial \(h_0\) of \(B\), write \(s_0+s_1B=\varpi^a B\zeta\), \(s_i\in K\), and set \(f(T)=h_0(T)-s_0-s_1T\). The correction has valuation \(2a+1-r\ge a+2\), and \(f\) is Eisenstein over \(K\). Its reduction at the first changed grade is nonscalar; a quadratic polynomial over \(F\) cannot improve that grade in either coefficient. If a root \(\alpha\) were quadratic over \(F\), its quadratic polynomial over \(K\) would coincide with a quadratic over \(F\), contradicting the nonscalar first change. Hence \(D=F[\alpha]=K[\alpha]\) is quartic. In the companion identification the trace coefficient for \(\beta-H\), \(\beta=\varpi^{-a}M_\alpha\), is exactly \(-\varpi^{-a}f(B)/B=\zeta\), and the critical-exponent calculation above gives \(k_0(\beta,\mathfrak A)=-r\).

The recursive character test recovers the given shell at this stratum. Put \(N=1+\frP^a\). Replacing \(\alpha\) by \(B\) gives \(U_D^1N=U_L^1N\) and \(D^\times N=L^\times N\), since their companions differ in grade \(2a-r\), and their uniformizers differ multiplicatively in grade \(2a-r-1\ge a\). In the full group \(H^1(\beta)=U_D^1H^{b_0}(H)\), one has \(H^{b_0}(H)=U_{\mathfrak B}^{b_0}N\). To specify the representation on which we read this
character, put \(t_0=\lceil r/2\rceil\),
\(J_L=L^\times U_{\mathfrak B}^{t_0}\), and write
\(\rho=\Ind_{J_L}^{E^\times\GL_2(\OO_E)}\Lambda_{\rm rel}\).
Since \(N\cap J_L=U_{\mathfrak B}^a\) acts trivially on
\(\Lambda_{\rm rel}\), on \(J_LN\) form
\(\Sigma=\Theta_0\otimes\operatorname{Infl}\Lambda_{\rm rel}\).
Its induction to \(J\) is \(\Theta_0\rho\).
It is this summand on the identity coset which is scalar
on \(U_L^1U_{\mathfrak B}^{b_0}\), including at even \(r\). The resulting character on \(H^{b_0}(H)\) is \(\Theta_0\psi_{\beta-H}\) by the full trace identity. Its restriction to \(U_D^1\) is a character of \(D^\times\)'s first units and the determinant condition in the maximal field is automatic. It is normalized by \(D^\times\) by the equality \(D^\times N=L^\times N\). These are the recursive conditions for a full simple character for \(\beta\). The corresponding \(J^1\) is \(U_D^1U_{\mathfrak B}^{\lfloor(r+1)/2\rfloor}N\), and its Heisenberg representation is the inflated relative one twisted by \(\Theta_0\). The finite quotient is \(k_2^\times\). Induction in stages gives the displayed compact induction with the prescribed genuine quartic type. See \cite[\S6.5, pp.~120--121]{BushnellTypes}, \cite[\S\S3.1--3.2]{BK}, and \cite[\S\S19.2--19.4]{BHGL2}.

The operations recover the input parameter intrinsically. The extended maximal simple type \((\widetilde J,\Sigma)\) is unique up to conjugacy. The Teichm\"uller subgroup \(C=\mu_K\) in its compact part is characterized up to pro-\(2\) conjugacy as an odd-order complement to \(J^1\), giving back \(K=F[C]\). Inside the centralizer of \(K\) the inducing group is \(I=\widetilde J\cap C_G(K)=L^\times(1+\frP_K^a)\). Indeed an \(E\)-linear matrix commuting with \(C\) modulo grade \(a\) can be averaged over \(C\) to give a multiplier in \(L\) with the same residue modulo that grade. If \(r\) is odd, the restriction to \(I\) gives the lower field character directly. If \(r\) is even, \(\Sigma|_C\) has each character over the prescribed central residue character once, except for one missing character \(\nu\). The remaining lines are \(I\)-stable. For a generator \(\eta\) of \(\widehat{C/\mu_F}\), write \(\lambda_\eta,\lambda_{\eta^2}\) for the \(I\)-characters on the \(\nu\eta,\nu\eta^2\) lines. The required lower type character is \(\lambda_\eta^2/\lambda_{\eta^2}\): on the scalar and ordinary part the two actions coincide, and the extra residue factors \(\eta^2\) cancel. This recovers \(\delta_L(\lambda_0\circ N_{L/E})\vartheta\) and the ordinary character by the compact restriction calculated above. Since \(q+1\) is odd and at least three the two indicated lines always exist. Rank two and induction now recover \(R\) up to the involution of \(K/F\), and then \(V\). Propositions~\ref{calcs:C3.11} and~\ref{calcs:C3.18}
give the scalar and quadratic comparisons throughout \(1\le r<a\).
The local converse theorem now identifies the quartics
obtained from any two presentations of \(V\), completing
the inverse on the stated family. See \cite[Theorem~8.4.1]{BK}, as recalled in \cite[p.~12]{BHLiftII}, and \cite[Corollary~19.4]{BHGL2}.
\end{proof}

\phantomsection\label{calcs:C3.20}

\section{The first boundary and the closest quadratic tests}\label{sec:group-C3.21}\runningguide{Part \thepart\quad\S\thesection\qquad The first boundary and the closest quadratic tests}

At the first boundary restriction to the approximating field loses
a sign. We recover the character on the genuine field from the
compact type and compare the closest quadratic tests with this label.

\subsection{The field character at the boundary}

\begin{lemma}[The field groups at the first critical boundary]\label{calcs:C3.21}
At the first boundary \(r=a\), the genuine and approximating field unit groups agree after enlargement by the ordinary subgroup, while the enlarged full field groups intersect with index two. Their joined representation is irreducible of dimension two, and its restriction to the approximating group does not determine the sign of the odd field scalar.
\end{lemma}
\begin{proof}
Here \(a\ge2,\ N_a=1+\frP^a,\ v_{\mathfrak A}(M_\alpha-B)=a\). Keep \(K/F\) unramified quadratic, let \(D=K[\alpha]\) be the genuine field, and \(L=K[B]\). The unit groups enlarged by \(N_a\) coincide, but their full field groups intersect in index two:
\begin{equation*}
\fitmath{.987\linewidth}{\begin{aligned}
 \OO_D^\times N_a&=\OO_L^\times N_a,\\
 (D^\times N_a)\cap(L^\times N_a)
 &=\varpi^{\mathbf Z}\OO_D^\times N_a
  =\varpi^{\mathbf Z}\OO_L^\times N_a .
 \end{aligned}}
\end{equation*}
Indeed the basis change sends \(s+t\alpha\) to \(s+tB\), with error of grade at least \(a\) on units, in both directions. Even-valuation elements are a scalar power of \(\varpi\) times a unit. For the odd coset, \(Q=M_\alpha-B\) is zero on the first vector and has an exact grade-\(a\) term on the other input grade. Thus \(QB^{-1}\) has just one nonzero component in \({\rm gr}^{a-1}\mathfrak A\). A nonzero leading multiplication operator from \(L\) of the same valuation has two nonzero components. Consequently \((M_\alpha-B)B^{-1}\) cannot be a multiplier modulo \(\frP^a\), which disjoins the two odd cosets. Also \(M_\alpha^2\) agrees with \(-pB-c\) modulo \(N_a\), since for \(f(T)=T^2+pT+c\) their difference \(-pQ\) has grade at least \(a+2\).

There is an explicit character for the missing action. Write \(h_0(T)=T^2+c_1T+c_0\), \(Q=\left(\begin{smallmatrix}0&s\\0&t\end{smallmatrix}\right)\) over \(K\), \(v=s+tB=-f(B)\), \(\Delta=\varpi^{-a}Q\), and \(\zeta=\varpi^{-a}v/B\). Direct multiplication gives
\begin{equation*}
\fitmath{.987\linewidth}{QB+BQ+c_1Q=M_v,\qquad
 \Delta+B\Delta B^{-1}\equiv M_\zeta \pmod{\frP^{1-a}} .}
\end{equation*}
In the second identity the omitted \(c_1\Delta B^{-1}\) has grade at least \(1-a\). Write \(\psi_\Delta(1+X)=\psi_F(\tr_F(\Delta X))\) and let the superscript \(B\) denote precomposition with \(n\mapsto B^{-1}nB\). The residue pairing gives
\begin{equation*}
\fitmath{.987\linewidth}{\psi_\Delta^B/\psi_\Delta=\psi_{M_\zeta}\quad\hbox{on }N_a .}
\end{equation*}
The layer characters have order two, and \(B^a\zeta\bmod B\) is the known nonscalar residue. The two characters are distinct and \(B^2\) fixes them, since its leading action on both grades is scalar. On both graded lines a field unit acts by the same residue multiplier from \(k_2^\times\), which commutes with the two components of \(\Delta\). The units thus preserve the layer characters. In particular, if a character of \(D^\times N_a\) extends the ordinary \(\psi_{H_{\rm gen}}\), then restricting it to the common subgroup and inducing to \(L^\times N_a\) gives an irreducible two-dimensional representation: conjugation by \(B\) changes its \(N_a\)-character by the displayed nontrivial factor. This determines the two constituents on the ordinary layer.

\proofstep{1}{Orbit of the boundary character}\hypertarget{proofstep:3048674}{}  The integral normalizer of \(\psi_{H_{\rm gen}}|_{N_{a+1}}=\psi_\gamma|_{N_{a+1}}\), inside the unit group of the chain order, is \({\rm GL}_2(\OO_E)N_{a-1}\). Indeed its condition is \([B,g]\in\frP^a\) by trace duality. The \(E\)-linear map that agrees with \(g\) on the first vector in each quadratic line differs from it on \(B\) times those vectors by grade \(a\). Thus the error has grade at least \(a-1\); the converse follows from \([B,\frP^{a-1}]\subset\frP^a\).

Identify both graded copies of \(k^2\) by powers of \(B\). Relative to \(\psi_\gamma\), characters of \(N_a\) extending this fixed restriction are labeled by two trace matrices \((C_0,C_1)\in M_2(k)^2\). Integral \(E\)-linear operators act on both by the same conjugation. Conjugation by \(1+X\in N_{a-1}\) acts by translation through the leading trace pairing of \([\gamma,X]\). Corrections involving \([\Delta,X]\) or the quadratic error in \(X\) have grade at least \(-1\ge1-a\), so none is seen on \(N_a\). If the two leading components of \(X\) are \(X_0,X_1\), the leading components of \([B,X]\), after transporting by \(B\), are \(X_0-X_1,X_1-X_0\). The common multiplier from \(\varpi^{-a}B^{2a}\) is a nonzero residue scalar. Thus the translation group is the whole diagonal copy \((Y,Y)\) of \(M_2(k)\), also when \(q=2\). The trace pairing shifts the input-grade index by \(a\); order the complementary grades so that the nonzero component of the companion difference comes first. In this ordering one has \((M_\xi,0)\) for the actual defect. Its orbit consists of all pairs with \(C_0+C_1\) conjugate to \(M_\xi\). Here \(\xi\in k_2\setminus k\) is the normalized nonscalar leading coefficient. The size is \(q^4\cdot q(q-1)\): the regular centralizer is \(k_2^\times\), and for a fixed sum one can choose \(C_0\) freely. The stabilizer inside the integral normalizer is the inverse image of \(k_2^\times\) in \({\rm GL}_2(\OO_E)\), multiplied by \(N_a\). Indeed a translation fixing the zero component is zero; its two equal leading input components come from an \(E\)-linear map and can be absorbed in the integral \(E\)-factor. This gives the full ordinary-layer orbit at \(r=a\).

There is a finite group accounting for the odd cosets as well. Put \(T=\varpi^{\mathbf Z}\OO_L^\times N_a,\ J_D=D^\times N_a,\ J_L=L^\times N_a\). The same companion identity gives \(B M_\alpha B^{-1}M_\alpha^{-1}\equiv1+v/B^2\bmod N_a\): the terms with \(2Q\) and \(c_1QB^{-1}\) disappear at this grade, and replacing \(M_\alpha^{-1}\) by \(B^{-1}\) in the correction has error of grade at least \(2a-2\ge a\). The commutator belongs to \(T\). Since \(T\) is normal in both groups, they normalize each other and \(J_DJ_L/T\simeq C_2\times C_2\). A field-type character \(\lambda_D\) of \(J_D\) as above and its \(B\)-conjugate have distinct restrictions to \(N_a\). Consequently its induction to \(J_DJ_L\) is irreducible of dimension two and restricts to \(\Ind_{T}^{J_L}(\lambda_D|_T)\). The two extensions of \(\lambda_D|_T\) to \(J_D\) give distinct representations on the join and the same restriction to \(J_L\). The action of the actual odd field scalar is therefore part of the data needed for the next signed comparison.
\end{proof}

\begin{proposition}[The genuine field label at every rational critical level]\label{calcs:C3.22}
For every \(1\le r\le2a-2\), the genuine quartic field character determines the associated rank-two representation over \(K\), and hence its induced quartic parameter. The compact and Weil candidates have the same determinant and scalar-twisted local factors. The untwisted factor detects the sign on the genuine field uniformizer.
\end{proposition}
\begin{proof}
Keep \(A=M_\alpha\), \(H=\varpi^{-a}A\), \(m=2a-1\), \(j=2a-r\) and \(2\le j\le2a-1\). Write \(t=\lceil r/2\rceil\), \(h_1=\lfloor r/2\rfloor+1\), \(N_i=1+\frP^i\), \(N_{i,K}=N_i\cap\GL_K(D)\) and \(U_{\mathfrak B}^i=1+B^iM_2(\OO_E)\). The simple-character recursion gives \(H^1=U_D^1U_{\mathfrak B}^{h_1}N_a\), \(J^1=U_D^1U_{\mathfrak B}^{t}N_a\), and \(\widetilde J=D^\times J^1\). The inducing representation \(\Lambda\) restricts to the scalar \(\psi_H(1+X)=\psi_F(\tr_F(HX))\) on \(N_a\). The ordinary-character depth is \(a=\lfloor m/2\rfloor+1\). These statements allow \(r\ge a\).

\proofstep{1}{Scalar action of the true uniformizer}\hypertarget{proofstep:3053074}{}  The element \(AB^{-1}-1\) has chain grade \(j-1\). Since \(B\) centralizes \(U_{\mathfrak B}^t\) and \(j-1+t=2a-1-\lfloor r/2\rfloor\ge a\), the commutator of \(A\) with \(U_{\mathfrak B}^{t}\) belongs to \(N_a\). The same holds on \(N_a\) by normalization and on \(U_D^1\) by commutativity. For every \(g\in J^1\) the remaining character is exactly one, by the identity
\begin{equation*}
\fitmath{.987\linewidth}{\tr_F\!\bigl(H(A^{-1}g^{-1}Ag-1)\bigr)
=\varpi^{-a}\tr_F(g^{-1}Ag-A)=0 .}
\end{equation*}
Thus \(\Lambda(A)\) commutes with the irreducible Heisenberg representation on \(J^1\) and is a scalar. The action on \(U_D^1\) is scalar because \(U_D^1\subset H^1\). The proof also works on the stabilizer of the ordinary \(N_a\)-character in the chain normalizer. Indeed trace duality then gives \(g^{-1}Hg-H\in\frP^{1-a}\) and hence \(A^{-1}g^{-1}Ag\in N_a\).

\proofstep{2}{Selecting the field character}\hypertarget{proofstep:3054025}{}  Replacing \(c+dA\) by \(c+dB\), with \(c,d\in K\), identifies \(U_D^tN_{a,K}=U_L^tN_{a,K}\). For \(c+dA-1\) of grade at least \(t\), the replacement error has grade at least \(j+t-1\ge a\). This works in both directions. For even \(r=2t\) one has \(t+1\le a\). Inside \(U_{\mathfrak B}^t\) the factors \(U_D^1N_a\) cut out exactly the multiplication subspace \(k_2\) in grade \(t\). Indeed a field unit congruent to one through grade \(t-1\) belongs to \(U_D^t\), and the replacement just proved identifies its digit with that of \(U_L^t\). Hence \(J^1/H^1=M_2(k)/k_2\), including \(a=r=2\). Conjugation by each \(s\in k_2^\times\setminus k^\times\) has no nonzero fixed vector on this quotient. In the decomposition of \(\End(\Lambda|_{J^1})\) into the Heisenberg operator lines indexed by \(J^1/H^1\), conjugation fixes only the scalar line. Hence \(|\tr\Lambda(s)|^2=1\). All the Teichm\"uller weights extend the same \(k^\times\)-character. If \(m_\nu\) denotes their multiplicities, character orthogonality gives \(\sum m_\nu^2=(q^2+q)/(q+1)=q=\sum m_\nu\). Exactly one of the \(q+1\) extensions is absent.

For odd \(r\) use the actual Teichm\"uller character of the one-dimensional \(\Lambda\). For even \(r\) use that unique absent character. Together with the scalar values on \(A,U_D^1\) and \(\psi_H\) on \(N_a\), this defines a character of \(J_D=D^\times N_a\). The prescriptions agree on \(U_D^a=D^\times\cap N_a\), and \(D^\times\) preserves \(\psi_H\). Write \(\lambda_D\) for the field character and \(\lambda_I\) for its extension to \(I=D^\times N_{a,K}\) by this rule. It agrees with \(\omega_\Pi\) on \(F^\times\), since the residue of \(\alpha^2/\varpi\) belongs to \(k^\times\). This is the intrinsically distinguished character for the fixed type. Indeed the centralizer of the Teichm\"uller group \(\mu_K\) in \(\widetilde J\) is precisely \(D^\times N_{a,K}\). After removing the \(D^\times\)-factor, average a representative in \(U_{\mathfrak B}^{t}\) under \(\mu_K\). Its order is odd. The average is in \(U_L^t\) and differs from the original centralizing element by \(\frP^a\). The preceding identification gives the assertion. At even \(r\), if \(\nu\) is the missing tame label and \(\eta\) generates \((k_2^\times/k^\times)^\wedge\), the characters on the occurring lines \(\nu\eta,\nu\eta^2\) give the missing centralizer character as their squared first character divided by the second. They agree on \(A,U_D^1,N_{a,K}\). Thus at \(r=a\) the character used in Lemma~\ref{calcs:C3.21} is specified even when its tame weight is absent from \(\Lambda\). The value on \(A\) is always the actual scalar. The integral type group modulo \(J^1\) is \(k_2^\times\), so its odd-order complements are conjugate under \(J^1\). Their \(F\)-span recovers \(K\) up to that conjugacy, leaving the two orientations. See \cite[Chapters~3 and~5]{BK} for simple characters and Heisenberg extensions.

\proofstep{3}{All rank-one tests}\hypertarget{proofstep:3056395}{}  Since \(v_D(H)=-m\) is odd, \(\lambda_I\) is an extended minimal quadratic type over \(K\). Write \(R\) for its local rank-two parameter and \(V=\Ind_{W_K}^{W_F} R\). For every character \(\chi\) of \(F^\times\) the two standard factors of \(\Pi\otimes\chi\) and \(V\otimes\chi\) agree. To see this, set \(h=\Sw(\chi)\), let \(C_\chi\) be its ordinary coefficient as above, and put \(Z=H+C_\chi\). When \(h<a\), \(Z/H\in U_D^1\), and when \(h\ge a\), \(Z/C_\chi\in U_D^1\). Thus \(\Lambda(Z)=\lambda_D(Z)\) in both cases. For \(h<a\) the Fourier dual of \(\frP^a\) is \(\frP^{1-a}\), so the Godement--Jacquet test is supported after transformation on the single coset \(ZN_a\). Over \(K\) it gives \(ZN_{a,K}\). For \(h\ge a\), compare the tests on \(N_{h+1}\) with the scalar reference of rank four over \(F\) and rank two over \(K\). As in Proposition~\ref{calcs:C3.1}, the dual cosets are \(ZN_h\) and \(C_\chi N_h\). At \(1+Y\in N_h\) the ordinary scalar cancels the difference of the variable Fourier phases. Both remaining integrands are \(\chi(\det(1+Y))^{-1}\psi_F(C_\chi\tr_F Y)\), also at \(h=a\). The reference factors agree by rank-one induction and squaring. The two centred factors are therefore
\begin{equation*}
\fitmath{.987\linewidth}{\begin{cases}
 \displaystyle\frac{\psi_F(\Tr_{D/F} Z)}
 {\lambda_D(Z)\,\chi(N_{D/F}Z)},&h<a,\\[6pt]
 \displaystyle w_F(\chi)^4\,\frac{\psi_F(\Tr_{D/F} H)}
 {\lambda_D(Z)\,\chi(N_{D/F}Z/C_\chi^4)},&h\ge a .
\end{cases}}
\end{equation*}
The conductor is \(4+2m\) in the first range and \(4+4h\) in the second. The Euler factors are one. In passing from \(K\) to \(F\) the induction multiplier is \(\lambda_{K/F}(\psi_F)^2=1\). Moreover \(\det V=\det R|_{F^\times}=\omega_\Pi\), by transfer and the fact that \(\dim R=2\). The two signs on \(A\) give opposite untwisted factors since \(v_D(H)=-m\) is odd. This proof treats every \(1\le r\le2a-2\), including both sides of the first boundary.
\end{proof}

\subsection{The closest test and recovery of the type}

\begin{lemma}[The arithmetic closest-test factor above the boundary]\label{calcs:C3.23}
For \(a\le r\le2a-2\), a maximizing quadratic test with any compatible field label has an arithmetic factor of Artin conductor \(8+2(m+r)\) and trivial Euler factor. The signed norm expression also applies to another same-depth ramified test whenever its polynomial defect lies between \(3\) and \(a+1\).
\end{lemma}
\begin{proof}
Write \(f(T)=T^2+pT+c_1\) for the polynomial of \(\alpha\) over \(K\) and \(h_0(T)=T^2+p_0T+c_0\) for a maximizing polynomial over \(F\). Put \(l=p_0-p,\ M=c_0-c_1,\ e=M+l\alpha,\ e'=M+lB\). Then \(d_1=v_D(e)=j+1\) lies in \([3,a+1]\). Apply Lemma~\ref{calcs:A2.2} and
Proposition~\ref{calcs:A2.4} first to
\(R\otimes(R^\sigma)^\vee\), with \(h_0\) replaced by
\(f^\sigma\). Both inputs have odd Swan \(m\) and
\(v_D(f^\sigma(\alpha))=j+1\le a+1\), so the compact gamma factor is a monomial. The signed comparison
gives the same monomial on the Weil side. Indeed one can first
make \(R\) and \(R^\sigma\) unitary by a common unramified twist.
In the quotient of the two Weil Euler factors the zeros and poles
then have distinct absolute values. Thus the monomial forces
\(\Hom_{I_K}(R^\sigma,R)=0\), where \(I_K\) denotes inertia.
In particular \(R^\sigma\) is not inertially equivalent to \(R\). Also \(R\) has no unramified quadratic self-twist, by its ramified odd-minimal type. Clifford theory now gives irreducibility of \(V\) and exactly two unramified self-twists.

Let \(T\) be the quadratic test with coefficient \(-\varpi^{-a}B\) and field character \(\lambda_T\) over \(E\). By Proposition~\ref{prop:tamelabel} the unramified restriction
has label \(\lambda_{T,K}(z)=(-1)^{v_L(z)}\lambda_T(N_{L/E}z)\). Set \(n=d_1-2=m-r,\ b=a-n=r-a+1\); write \([\,\alpha\,](x)\) for the coefficient of \(\alpha\) in \(x\in D\), and \(\bar e\) for the conjugate over \(K\). For \(u=u_0+u_1\alpha\in U_D^b\), set \(s(u)=u_0+u_1(B+l)\) and \(\mathcal S(u)=[\,\alpha\,](e(u-1))+u_1[\,\alpha\,](\alpha\bar e/u)\). The equal-odd-Swan calculation over the square residue field of \(K\), proved above, and local induction give the full arithmetic constant
\begin{equation*}
\fitmath{.987\linewidth}{w_F(V\otimes T)=
 \frac{\psi_K(2\varpi^{-a}l)}
 {\lambda_D(\varpi^{-2a}e)\,\lambda_{T,K}(-\varpi^{-2a}e')}
 q_K^{-n/2}
 \sum_{u\in U_D^b/U_D^a}
 \frac{\psi_K(\varpi^{-a}\mathcal S(u))}
 {\lambda_D(u)\,\lambda_{T,K}(s(u))}.}
\end{equation*}
Here \(q_K=q^2\) and \(\psi_K=\psi_F\circ\Tr_{K/F}\). The signs in the two endpoints follow by evaluating \(h_0(\alpha)=e\) and \(f(B)=-e'\). The exponent with the level-one additive character over \(F\) is \(2(4a-d_1)=2(m+r)\), the Artin conductor is \(8+2(m+r)\), and the Euler factor is one. The formula allows arbitrary test field labels with the indicated ordinary coefficient. In particular it gives the signed target on \(U_D^1/U_D^a\) at \(r=a\). For another same-depth ramified test use its polynomial and
recompute \(d_1\), \(n=d_1-2\) and \(b=a-n\).
The exponent is then \(2(4a-d_1)\), with Artin conductor
\(8+2(4a-d_1)\). This substitution works down to \(d_1=2\)
by Lemma~\ref{calcs:A2.2}. The induction constant is
\(\lambda_{K/F}(\psi_F)^4=1\) throughout.
\end{proof}

\begin{proposition}[Inversion of the type data above the critical boundary]\label{calcs:C3.26}
For \(a\le r\le2a-2\), normalized odd-minimal rank-two type data over \(K\), with genuine quartic generator, rational leading square, and maximizing defect \(j=2a-r\), determine the inverse quartic compact type. This is an exhaustion statement for these type data, up to conjugation and the orientation of \(K/F\); comparisons with other quadratic tests are separate assertions.
\end{proposition}
\begin{proof}
Consider normalized odd-minimal rank-two data over \(K\) whose true generator \(A\) has rational leading square, degree four over \(F\), and maximizing defect \(j=2a-r\) in this range. The data consist of the character \(\lambda_I\) on \(I=D^\times N_{a,K}\). We construct the inverse on compact types independently of the signed comparison of quadratic pairs.

Put \(h=\lfloor r/2\rfloor+1\), \(t=\lceil r/2\rceil\), \(P_h=U_{\mathfrak B}^hN_a\). Write \(H_0=\varpi^{-a}B\), \(\zeta=-\varpi^{-a}f(B)/B\), and take the level-one character \(\psi_0\) of the approximation as in Lemma~\ref{calcs:C3.9}. For a fixed generator the recursive simple character on \(P_h\) must restrict on \(U_L^h\) to \(\lambda_0\circ N_{L/E}\) times \(\psi_0(\Tr_{L/E}(\zeta(\ell-1)))\), with \(\lambda_0\) ordinary for \(H_0\). The prescribed \(\lambda_I\) need not meet that requirement for this particular generator. One can always meet it within the given ordinary type. Indeed \(U_L^h\subset I\) by \(j+h-1\ge a\). Divide the given character there by the displayed one. The quotient kills \(U_L^a\); since \(2h\ge a+1\) it is an additive character in \(\ell-1\). Perfect trace duality for the level-one character \(\psi_0\circ\Tr_{L/E}\) writes it as \(\psi_0(\Tr_{L/E}(y(\ell-1)))\) for \(v_L(y)\ge1-a\). Write \(\varpi^a B y=u_0+u_1B\) with \(u_i\in K\), and use the companion of \(f'=f-u_0-u_1T\) in place of \(f\). Indeed \(v_L(\varpi^a B y)\ge a+2\), and the second-coordinate functional costs one grade. Hence \(A'-A\in\frP^{a+1}\). The new coefficient differs from \(H\) by \(\frP^{1-a}\), so the ordinary character on \(N_a\) is unchanged. Also \(A'A^{-1}\in N_{a,K}\), and the same unit substitution in both directions preserves \(I\). The digit in grade \(j\le a\) is unchanged and the relative coefficient is exactly \(\zeta+y\).

Set \(H'=\varpi^{-a}A'\). On \(P_h\) multiply the ordinary lift
of \(\lambda_0\) by \(\psi_{H'-H_0}\). The lift uses
\(\lambda_0\circ\det_E\) on \(U_{\mathfrak B}^h\) and
\(\psi_{H_0}\) on \(N_a\). They agree on \(U_{\mathfrak B}^a\)
by the ordinary law and the determinant expansion there. The
correction is a character since \(2h>r\). On \(N_a\) its value is \(\psi_H\). It agrees with \(\lambda_I\) on \(U_{D'}^h\), \(D'=K[A']\), since these units equal \(U_L^h\) modulo \(N_{a,K}\), and the adjustment made the two restrictions equal there. It is invariant under \(D'^\times\). For \(A'\) this is the trace-zero commutator already proved, and \(K^\times\) normalizes the construction. For a unit \(g=c+dA'\) compare with \(\ell=c+dB\). Against \(b'=1+X\in U_{\mathfrak B}^h\), the two conjugates differ in grade at least \(j+h\). Their ordinary linear trace against \(H'\) is zero. Indeed \(g\) centralizes \(H'\), and the restriction of \(X\mapsto\tr_F(H'X)\) to the \(E\)-linear algebra is invariant under \(L^\times\): its trace coefficient is in the centralizer of \(K\) in that algebra, namely \(L\). On dividing the two conjugates the extra term has grade at least \(j+2h-m=1-r+2h>0\) after multiplication by \(H'\). Conjugation by \(\ell\) preserves the determinant character and the relative trace coefficient. It follows that the two conjugates have equal character values. Combining this character on \(P_h\) with \(\lambda_I|_{U_{D'}^1}\) gives the full recursive simple character on \(H^1=U_{D'}^1P_h\).

Any two such constructions agree on \(N_a\) and on \(U_L^h\). Their ratio on \(P_h/N_a\) is a \(\mu_K\)-invariant character of the additive group \(B^hM_2(\OO_E)/B^aM_2(\OO_E)\). Averaging over the odd group \(\mu_K\) identifies its fixed subgroup with the image of \(U_L^h\), and determines an invariant character on the whole quotient from its restriction there. The restriction on \(U_{D'}^1N_a\) is already fixed by \(\lambda_I\) and \(\psi_H\), since \(U_{D'}^1N_{a,K}=U_D^1N_{a,K}\). Thus the full simple character and its Heisenberg representation are unique. Its extension
can be made directly. The calculation in Step~1 of
Proposition~\ref{calcs:C3.22} gives a trivial action of
conjugation by \(A'\) on the Heisenberg operators.
Use the scalar \(\lambda_I(A')\) for this generator.
A generator of \(\mu_K\) preserves the simple character,
so has an intertwiner by uniqueness. Scale its
\((q^2-1)\)-st power to one. These two commuting choices
give an extension, since \(A'\) and \(\mu_K\) split
\(D'^\times/U_{D'}^1\). The remaining freedom is a
character of \(\mu_K\). Its action by translation on the
single weight for odd \(r\), or the omitted weight for
even \(r\), selects exactly one extension with the
prescribed label. The scalar prescription on \(\varpi\)
then follows from \(\varpi/(A')^2\in\OO_{D'}^\times\)
with rational residue. Different maximizing quadratic companions differ in chain grade at least \(j\). Replacing one by another in the centralizer orders changes an element at depth \(h\) or \(t\) by grade at least \(j+h-1\) or \(j+t-1\), both at least \(a\). Hence \(P_h,H^1,J^1,\widetilde J\) and the uniqueness argument agree. Two normalized presentations of the same ordinary \(K\)-type differ on the scaled generator by grade at least \(a+1\), by duality on \(N_{a,K}\); the change of normalized companion basis is in \(N_{a,K}\) after choosing the same initial vector. Conjugation and the orientation of \(K/F\) give the usual identifications. This proves exhaustion in both directions within this specified class of type data. Signed comparisons with other supercuspidal quadratic tests remain separate assertions.
\end{proof}

\begin{lemma}[A rank-one form of the arithmetic unit sum]\label{calcs:C3.27}
In the range \(a\le r\le2a-2\), the arithmetic unit sum for a maximizing or nonmaximizing same-Swan quadratic test is a rank-one local constant multiplied by its explicit field endpoints and additive phase. The normalized expression is independent of the chosen character extension; at defect two its unit quotient is a point.
\end{lemma}
\begin{proof}
We use the bases \(1,X\) and \(1,Z\), \(X=\alpha,\ Z=B\), over \(K\).
Write \(M_X,M_Z\) for multiplication in these bases, \(b_X,b_Z\)
for the second coordinates, and \(\phi(y)=\psi_K(\varpi^{-a}y)\).
The explicit arithmetic sum above admits a reduction valid for all \(a\le r\le2a-2\), and for nonmaximizing same-Swan tests as well. More generally use any ramified test polynomial with \(2\le d_1=v_D(e)\le a+1\), and put \(b'=a+2-d_1,\ \rho=2a+1-d_1\). On \(U_L^{b'}\) there is a genuine character \(\mu=(\lambda_I\lambda_{T,K})|_{U_L^{b'}}\): for \(u=u_0+u_1\alpha\in U_D^{b'}\), the matrices \(M_Z(s(u))\) and \(M_X(u)\) differ by \(u_1(lI-e\otimes b_X)\), which has grade at least \(b'+d_1-2=a\). Here \(v_K(u_1)\ge\lfloor b'/2\rfloor\), and \(2v_K(l)\ge d_1-1\). The substitution \(u\mapsto s(u)\) gives a bijection on the quotients modulo \(U^a\) by the two integral bases. We use \(\psi_L^0=\psi_0\circ\Tr_{L/E}\) and \(\zeta=\varpi^{-a}e'/B\), also for this test. Then the normalized sum is
\begin{equation*}
\fitmath{.987\linewidth}{G=q_K^{-(d_1-2)/2}
   \sum_{v\in U_L^{b'}/U_L^a}
    \mu(v)^{-1}\psi_L^0\bigl(\zeta(v-1)\bigr).}
\end{equation*}
Indeed, put \(v=s(u)\) and \(R=M_Z(v)M_X(u)^{-1}-1\). The rank-one
formula above gives
\[
 \tr_K(M_X(\alpha)R)
 =u_1\{l\Tr_{D/K}(\alpha/u)-b_X(e\alpha/u)\}
 =-u_1 b_X(\alpha\bar e/u),
\]
since \(e=M+l\alpha\) gives \(b_X((e-\bar e)z)=l\Tr_{D/K}z\).
Thus the ordinary factor in \(\lambda_I(v)/\lambda_D(u)\) contributes
precisely the second term of \(\mathcal S(u)\) on inversion.
Expanding \(e'=M+lB\) and \(v=u_0+u_1(B+l)\) gives
\(b_Z(e'v)=b_X(eu)\) since \(l=p_0-p\). Hence the first term gives
\(\psi_L^0(\zeta(v-1))=\phi(b_Z(e'(v-1)))\). On \(U_L^a\) the two ordinary coefficients add to
\(\varpi^{-a}(M_X(X)-M_Z(Z))\). Its trace against \(M_Z(y)\)
is \(\varpi^{-a}b_Z(e'y)\). Thus \(\mu(1+y)=\psi_L^0(\zeta y)\)
there and \(v_L(\zeta)=-\rho\). For any extension of \(\mu\) to \(L^\times\), the Tate sum of conductor \(\rho+1\) therefore contracts over \(U_L^a/U_L^{\rho+1}\), forcing \(v\in U_L^{b'}\) and contributing \(q_K^{b'}\). The resulting normalization is the one in the display. In particular \(\mu(\zeta)w_L(\mu,\psi_L^0)=\psi_L^0(\zeta)G=\phi(l)G\), independent of the extension. The full arithmetic factor is obtained by multiplying \(G\) by its explicit two endpoint characters and phase above. For \(d_1=2\) the unit quotient is a point. This gives the arithmetic target for both maximizing and nonmaximizing tests.
\end{proof}

\subsection{Maximizing tests and the residual sign}

\begin{lemma}[The compact closest-test conductor above the boundary]\label{calcs:C3.28}
For every maximizing ordinary quadratic test with \(a\le r\le2a-2\), the compact Rankin--Selberg factor has Artin conductor \(8+2(m+r)\) and trivial Euler factor, agreeing with the arithmetic conductor.
\end{lemma}
\begin{proof}
We use the compact functional equation.

Put \(s_1=j-1=m-r,\ k_1=a-s_1=r-a+1\), so \(1\le s_1,k_1<a\). The stabilizer of the ordinary character \(\psi_H|_{N_a}\) in the unit group of the quartic chain is
\(\OO_D^\times U_{\mathfrak B}^{k_1}N_a.\)
To see this, the stabilizer condition on a unit \(g\) is \([A,g]\in\frP^{a+1}\), with additive commutator. Split the \(F\)-endomorphisms into their \(K\)-linear and \(K/F\)-semilinear parts, using a coefficient Frobenius that fixes the basis \(1,\alpha\). This decomposition respects every chain ideal since \(K/F\) is unramified. On the first component subtract multiplication by the value at \(1\). Applying the commutator to \(1\) shows that the difference from this multiplication on \(\alpha\) is of grade at least \(a+1\), so the difference map is in \(\frP^a\). The same division on the linear multiplier of the semilinear component leaves \(M_z(A^\sigma-A)\) modulo \(\frP^{a+1}\). Its grade is \(v_D(z)+j\) by the first nonscalar digit. Thus \(z\in\pp_D^{k_1}\). At this depth replacement of \(\alpha\) by \(B\) changes multiplication by grade at least \(j+k_1-1=a\). The stabilizer ring is consequently \(\OO_D+B^{k_1}M_2(\OO_E)+\frP^a\); conversely its three summands satisfy the commutator condition. Taking units gives the display. The coarser stabilizer on \(N_{r+1}\) is \(\GL_2(\OO_E)N_{s_1}\), by the companion basis applied to \([B,g]\in\frP^{j}\). The index of the true stabilizer here is \(q^{4k_1}[\GL_2(\OO_E):\OO_L^\times U_{\mathfrak B}^{k_1}]=q^{6k_1-1}(q-1)\). Indeed the two grade tracks give \(q^4\) transverse choices per step, and \(\OO_D^\times\cap U_{\mathfrak B}^{k_1}N_a=U_D^{k_1}\). At \(k_1=1\) this is the ordinary orbit computed at the boundary.

Choose the integral \(E\)-basis \(1,C\) of \(L\), where \(C=B^r\zeta=\varpi^{-a}B^{r-1}e'\) has nonscalar residue. This choice matters for the Whittaker character beyond the first digit. Write \(b_B(x)\) for the \(B\)-coefficient in \(x\in E\). In these two lines the upper-left block of \(H\) is exactly \(H_0=\varpi^{-a}B\), and its lower-left block is the map \(x\mapsto B^{1-r} b_B(x)\). This follows by applying \(H-H_0\) to the first line. Put \(S=H_0B^{-r}\), \(d=m+r\). On the two lines use \((1,H_0)\) and \((S,t_F H_0 S)\), the second pair in the \(C\)-line. If \(H_{22}\) is its diagonal block, choose \(t_F\) to be the \(H_0\)-coefficient of \(S^{-1}H_{22}(S)\). It is in \(1+\pp_F\): after removing \(H_0\) the chain grade is at least \(-r\ge-(2a-2)\). In these bases, on \(U_4\cap N_a\) the ordinary character is exactly the standard physical upper character. For the middle root this is the rank-one trace identity \(\tr_F(H_{21}Z)=\varpi^a b_B(ZS)\). The last root is normalized by \(t_F\).

Induce \(\Lambda\) to \(\mathcal J=E^\times \GL_2(\OO_E)N_{s_1}\). Indeed \(AB^{-1}\in N_{s_1}\), and the unit substitution gives \(\widetilde J\subset\mathcal J\). Start on the true \(N_a\)-weight. Its integral stabilizer meets the physical upper group in
\(n_E(\pp_E^{k_1})(U_4\cap N_a)\).
Indeed an upper element fixes \(1\), so its \(\OO_D^\times\)-factor in the stabilizer formula is \(1\) modulo \(\pp_D^{k_1}\), and can be absorbed into \(U_{\mathfrak B}^{k_1}N_a\). The two diagonal upper blocks fix respectively \(1,S\); approximation by integral \(E\)-multipliers then puts them in \(N_a\), leaving the stated cross-block. On \(n_E(\pp_E^a)\) the character is prescribed by the middle root. On \(n_E(x)\) the prescribed physical character is
\(\psi_F(\varpi^a b_B(xS))=\psi_0(B^{-r}x)\), where the last
identity uses \(S=\varpi^{-a}B^{1-r}\). Its extensions from depth
\(a\) to depth \(k_1\) differ by the characters
\(x\mapsto\psi_0(B^{-r}u x)\) with \(u\in\pp_E^{r+1-a}
=\pp_E^{k_1}\). All are therefore conjugate by
\(\diag(1+u,1)\) in the true stabilizer. Hence there is a vector on the true weight with the specified physical character on this upper stabilizer. Averaging it over \(U_4\cap\mathcal J\) against the inverse character is nonzero: the terms outside its stabilizer are on distinct ordinary weights, and terms within its stabilizer add. Pairing the original vector against this average gives a genuine Whittaker function \(W\), normalized to be one at the identity.

In the direct integral write the test variable \(g=M_t k\) modulo upper unipotents, with \(k\in K_a=1+\frP_2^a\). The fixed last covector forces \(v_E(t)=0\). If \(i=v_E(t-1)<a\), compare right and left covariance by \(n_E(x)\) for \(v_E(x)=r-i\ge k_1\). The leading term \((t-1)xS\) has grade \(-m\), detected on varying the leading digit of \(x\). The error \(t(k-1)(xS)\) has grade at least \(a-i-m\ge1-m\), where the corresponding additive character is trivial. Hence \(t\in U_E^a\). The direct integral is precisely the quotient volume of \(K_a\), since \(H_{11}=H_0\) cancels the test representation's opposite ordinary character. In the dual integral the inverse first column is the fixed third vector \(SC\), of grade \(-d\). The left physical unipotent fixes \(1\) and \(\mathcal J\) preserves the chain up to scalar shift. Consequently the chain shift is \(d\) throughout dual support and the determinant degree is \(2d\). The nonzero direct integral and the local functional equation give the asserted conductor without a Plancherel comparison. Changing only the true odd-uniformizer sign amounts to an unramified quartic twist on \(\GL_4(F)\), so it changes this pair root by \((-1)^{m+r}\).

\proofstep{1}{The true field endpoint}\hypertarget{proofstep:3074803}{}  There is an exact simplification before taking the remaining compact matrix coefficient. The true field endpoint \(t_D=M_X(e_0)^{-1}\), \(e_0=\varpi^{-2a}e\), has chain valuation \(d\). With \(c_*=S^{-1}\) we have
\[
 c_*t_D^{-1}=M_Z(C)\bigl(I+l\,{\bf1}\otimes b_X\bigr).
\]
Indeed \(M_Z(e')=M_X(e)(I-l\,{\bf1}\otimes b_X)\), where
\(b_X\) is the \(K\)-valued second coordinate in the companion
basis. The rank-one error has square zero, and \(c_*\varpi^{-2a}e'=C\).
The calculations below evaluate the resulting coefficient on the genuine cyclic Whittaker vector, using the finite Heisenberg representation at even critical level.
\end{proof}

\begin{proposition}[Maximizing quadratic tests above the critical boundary]\label{calcs:C3.30}
For \(a\le r\le2a-2\), every maximizing quadratic test \(\tau\), with any compatible field label and parameter \(T\), satisfies
\[
 \gamma_F(s,\Pi\times\tau,\psi_F)
 =\gamma_F(s,V\otimes T,\psi_F),\qquad
 a_F=8+2(m+r),\qquad L_F=1.
\]
\end{proposition}
\begin{proof}[Common reduction and the case of odd \(r\)]
Both parities admit the same change of test companion and the same
cyclic matrix identities. The final unit sum is scalar for odd \(r\).
For even \(r\) it is a trace on the finite Heisenberg representation.

Write \(s_1=m-r,\ k_1=r-a+1,\ d=m+r\). In the cyclic calculation
put \(j=\lceil r/2\rceil,\ h=\lfloor r/2\rfloor+1\). Then
\[
 s_1\ge1,\quad j+s_1\ge a,\quad 2h>a,\quad a+h-r>0,\quad
 2j+s_1=m+(r\bmod 2).
\]
In \(e=M+l\alpha\) the two terms have opposite valuation parity.
Since \(v_D(e)=s_1+2\), odd \(r\) gives \(v_D(M)=s_1+2\)
and \(2v_K(l)\ge s_1+2\), while even \(r\) gives
\(2v_K(l)=s_1+1\) and \(v_D(M)\ge s_1+3\).
In either case \(v_K(l)\ge a+1-h\).

Choose \(\lambda_0\) for \(H_0=\varpi^{-a}B\) by the restriction
\((\lambda_0\circ\det_E)\psi_{H-H_0}\) of the source simple
character on \(U_{\mathfrak B}^h\). Its product
\(\chi=\lambda_0\lambda_T\) with the opposite test label is
trivial on \(U_E^a\) by the two ordinary laws.

\proofstep{1}{Variation over all test field labels}\hypertarget{proofstep:3077245}{}  If \(h=a\) there is nothing to change. Otherwise let the initial \(\lambda_T\) be arbitrary with this ordinary test. Choose \(C_\chi\in E,\ v_E(C_\chi)\ge1-a\), such that \(\chi(1+x)=\psi_0(C_\chi x)\) on \(\pp_E^h\); this is possible since \(2h>a\). Write \(w=u_0+u_1B=\varpi^a B C_\chi\), with \(u_0,u_1\in F\). Replace the test companion by that of \(T^2+(p_0+u_1)T+c_0+u_0\). Since \(v_E(w)\ge a+2\), \(B'-B=-w\otimes b_B\) has grade at least \(a+1\); the full rank-two inducing group, its character, and the maximizing depth are unchanged. The new field torus is \(E'=F[B']\). For \(y=y_0+y_1B\in\pp_L^h\) put \(y'=y_0+y_1B'\). Write \(U,U'\) for the two multiplication matrices of \(1+y,1+y'\).
Then \(R=U'U^{-1}-1\) has grade at least \(a+h\). To compare
the test characters on the two tori let \(\sigma\) act on the
\(K\)-coefficients of the matrices. The norm ratio satisfies
\[
 (U'^\sigma U')(U^\sigma U)^{-1}
 \equiv I+R^\sigma+R\pmod{\frP^{a+2h}},
\]
since \(U^\sigma\in 1+\frP^h\). Both norm matrices belong to the same test group over \(F\). As \(a+2h>m\), their character ratio
is \(\psi_K(-\tr_K(H_0 R))\) by the ordinary law.
The source ratio is \(\psi_K(\tr_K(H R))\). Thus the product
is unchanged by \(a+h-r>0\). The new offset coefficients are \(M'=M+u_0,\ l'=l+u_1\). Direct polynomial division gives
\begin{equation*}
\fitmath{.987\linewidth}{b_{B'}\bigl((M'+l'B')y'\bigr)-b_B\bigl((M+lB)y\bigr)
   =b_B(wy)-u_1(l+u_1)y_1 .}
\end{equation*}
The last term has valuation at least \(a+1\), by \(v_K(u_1)\ge\lceil(a+1)/2\rceil,\ v_K(l)\ge a+1-h,\ v_K(y_1)\ge\lfloor h/2\rfloor\), and \(h\le a-1\). Indeed its order is at least
\(\lceil(a+1)/2\rceil+(a+1-h)+\lfloor h/2\rfloor\ge a+1\). The first term gives exactly the additional character \(\psi_L^0(C_\chi y)\), including the test norm, since the quadratic norm cross term has depth \(2h>a\). It follows that in the new presentation the joint character on \(U_{L'}^h\) is just the new relative ordinary trace character. Equivalently its residual \(\chi'\) is trivial on \(U_{E'}^h\), using surjectivity of the unramified norm on principal units. The recursive restriction of the quartic type is determined by that character and the ordinary subgroup by the centralizer averaging proved above. We can therefore calculate in a presentation with
\(\chi|_{U_E^h}=1\) for both parities. The unadapted value is
given by the arithmetic sum in Lemma~\ref{calcs:C3.23}.
\proofstep{2}{Cyclic coordinates and the matrix identities}\hypertarget{proofstep:3079350}{}  Put \(x=\varpi^{-a}\alpha\), \(p_*=\varpi^{-a}p_0,\ n_*=\varpi^{-2a}c_0\), \(g(X)=X^2+p_*X+n_*\), \(e_0=g(x)\), \(m_0=\varpi^{-2a}M\), \(l_*=\varpi^{-a}l\), and \(P=\Tr_{K/F}l_*\). Thus \(e_0=m_0+l_*x\). We use the true cyclic basis \(1,x,e_0,xe_0\), in which the generic upper character is the trace against \(x\). On a single \(F^2\)-plane put \(G=\left(\begin{smallmatrix}0&-n_*\\1&-p_*\end{smallmatrix}\right)\), the test companion, \(J_0=E_{12}\), \(n(P)=I+P J_0\). Write \(e_0^2=A(x)+D(x)e_0\) with \(A(X)=a_0+a_1X,\ D(X)=b_0+PX\). Taking the two \(K/F\)-conjugates of \(e_0=m_0+l_*x\) and eliminating \(x^2\) gives
\begin{equation*}
\fitmath{.987\linewidth}{b_0=\Tr m_0-Nl_*,\quad
 a_0=n_*Nl_*-Nm_0,\quad
 a_1=p_*Nl_*-\Tr(m_0l_*^\sigma),\quad
 A(H_0)=-\varpi^{-4a}N_{L/E}(M+lB).}
\end{equation*}
Multiplication by \(e_0\) and by \(x\), in two \(F^2\)-blocks, has the form
\begin{equation*}
\fitmath{.987\linewidth}{E_0=\begin{pmatrix}0&A_1\\I&D_1\end{pmatrix},\quad
 A_1=M_{A(H_0)}n(P),\quad D_1=M_{D(H_0)}n(P)+a_1J_0,\qquad
 x_{11}=G,\quad x_{21}=J_0,\quad x_{22}=G+D_1J_0 .}
\end{equation*}
In particular \((D_1)_{21}=P\) and \((D_1)_{11}-(D_1)_{22}=p_*P-P^2\). These identities follow by applying \(e_0\) to \(e_0,xe_0\) in the chosen basis. They account for the last-coordinate change when the two traces differ.

The cyclic identities hold for both parities. For the lattice estimates
assume first that \(r\) is odd and use the integral \(E\)-basis \(1,C\) with \(C=\varpi^{-a}B^{r-1}e'\). In its \(C\)-line scale the cyclic second plane by \(S\). The map from the resulting split coordinates to the actual cyclic coordinates differs from the identity in grade at least \(v_D(l)-1\ge s_1+1\): the fourth vector is changed from \(H_0SC\) to \((H_0+l_*)SC\) and the other three agree. Conjugation by this change preserves \(U_{\mathfrak B}^hN_a\), since \(s_1+h\ge a\). Also
\(D'=D_1M_S^{-1}\equiv M_{\Tr_{L/E} C}\bmod\frP_2^{s_1+1}\)
and \(U_P=M_S n(P)M_S^{-1}\in 1+\frP_2^{s_1+1}\) fixes \(S\). For the first congruence use \(D(H_0)=\varpi^{-2a}(\Tr_{L/E}e'-N_{K/F}l)\). After multiplication by \(S^{-1}\), the norm term has grade at least \(s_1+2\), the \(a_1J_0\) term has grade at least \(s_1+1\), and \(n(P)-I\) already has grade at least \(s_1+1\). Here \(M_w\) denotes multiplication by \(w\) on the single \(E\)-line.

The true inducing character yields \(W(nj)=\psi_{U_4}(n)\Lambda(j)\) on \(U_4\widetilde J\). In the cyclic flag the first three flag spaces are the same as in the split coordinates. On the intersection the diagonal upper blocks fix \(1,S\), and the field factor is in \(U_D^h\) since the first vector is fixed. As \(h+s_1\ge a\), this gives \(n_E(\pp_E^h)(U_4\cap N_a)\) as before. The cyclic trace on these two subgroups is the physical character, so \(W(1)=1\). For use in computing its compact part, if \(X\) has grade at least \(h\) and an \(E\)-linear approximation \(X_E\) with \(X-X_E\in\frP^{h+s_1}\), the simple-character formula is
\begin{equation*}
\fitmath{.987\linewidth}{\Lambda(1+X)=\lambda_0(\det_E(1+X_E))\,
 \psi_F\bigl(\tr_F(xX-H_0X_E)\bigr).}
\end{equation*}
Indeed division by \(1+X_E\) produces an ordinary factor whose trace differs from the displayed linear trace by grade at least \(2h+s_1-m=1\). In this formula \(H_0\) acts as the same \(E\)-scalar on both lines. In particular the compact value on the direct \(\diag(M_t,I)\), \(t\in U_E^h\), is \(\lambda_0(t)\), since the upper-left cyclic block is \(G\). If \(i=v_E(t-1)<h\), conjugate the upper root \(n_E(z)\) with \(v_E(z)=r-i\ge h\) by \(\diag(M_t,I)\). The ratio \(\psi_0(B^{-r}(t-1)z)\) is nontrivial for a suitable leading digit, excluding that cell. The direct integral therefore remains \(M_a q^{a-h}\),
where \(M_a=\vol((U_2\cap K_a)\backslash K_a)\) and
\(K_a=1+\frP_2^a\) on a single quadratic line.

We give the disintegration used here and for the other test
companions. In the dual integral let \(g\) be the variable before
inverse transpose and \(G=w_2{}^t g^{-1}\) the physical test
argument, with \(w_2\) the exchange matrix. Then
\[
 Q(G,Z_0)=\begin{pmatrix}0&I\\G&Z_0\end{pmatrix},
 \quad Z_0=-G\,{}^t(x_1,x_2)(0,1),\qquad
 |\det g|^{-s}=|\det G|^s .
\]
The quotient measure is preserved, since the automorphism
\(g\mapsto w_2{}^tg^{-1}w_2\) has order two and acts by
negation on the upper root, and the remaining right translation
preserves the quotient measure. The test support is a union of
\(U_2 M_t K_a\). Each \(M_t\) normalizes the chain group,
so every quotient cell has measure \(M_a\) by right translation.
The cells are indexed modulo \(U_E^a\). Indeed if a field
multiplier is upper unipotent times \(K_a\), apply its inverse
to the first vector. This puts the inverse multiplier in \(U_E^a\),
and the converse is immediate. The same statements hold for
any Eisenstein test companion on this chain, using its own field.
One may consequently use probability measure on the full
\(K_a\) in each cell, after multiplying by \(M_a\).

For the row, use common coordinates \(1,B\) and measure the
map \(Z=M_S Z_0\) by its value on \(H_0=\varpi^{-a}B\).
It kills \(1\) and sends \(H_0\) to
\(-S G(x_1+x_2H_0)\), with \(G\) acting in the physical
basis. The absolute Jacobian is
\(q^{d+a}|\det G|\), since \(v_E(S)=-d\).
Translations among maps killing \(1\) preserve this measure.
For a nonnegative integer \(c\), the condition
\(Z\in\frP_2^{a+c}\) is exactly
\(Z(H_0)\in\pp_E^{1-a+c}\), by the two ideal generators.
This lattice has coordinate volume \(q^{a-c}\) since
\(\vol(\OO_F^2)=q\). Thus the corresponding row volume is
\(q^{-d-c}|\det G|^{-1}\). At \(v_F(\det G)=2(d+c)\)
the product with the determinant weight is
\(q^{2(d+c)(1/2-s)}\). Here \(c=0\). In the nonmaximizing
calculation the additional row depth is
\(c=m-r-(d_1-2)\) and \(d+c=4a-d_1\).

\proofstep{3}{Reduction of the full dual row}\hypertarget{proofstep:3083061}{}  Pull the test ordinary \(k\in K_a\) through the right \(\diag(k,I)\); the source trace there is \(G\), canceling the test. Extract the genuine right field element \(e_0^{-1}\), contributing \(\lambda_D(e_0)^{-1}\). In cyclic coordinates the remaining matrix, with \(t\) the test field multiplier, is
\begin{equation*}
\fitmath{.987\linewidth}{\begin{pmatrix}0&I\\M_t&Z\end{pmatrix}E_0
   =\begin{pmatrix}I&D_1\\ Z&M_t A_1+ZD_1\end{pmatrix},\qquad Z(1)=0 .}
\end{equation*}
Write \(u=t A(H_0)\). The bounds on \(D'\) and \(U_P\) show that in the scaled coordinates this is \(\left(\begin{smallmatrix}I&D'\\Z'&M_uU_P+Z'D'\end{smallmatrix}\right)\), \(Z'=M_S Z\). It fixes \(1\); hence any compact factor on the support is in \(U_{\mathfrak B}^hN_a\). Its determinant is a unit, so \(u\) is a unit. If \(n_2\) is the lower diagonal block of the physical upper factor and \(j'\) the compact factor, then \(Z'=n_2j'_{21}\) and \(M_uU_P=n_2(j'_{22}-j'_{21}D')\). The parenthesis is \(I\bmod\frP_2^h\) and is \(E\)-linear modulo \(\frP_2^a\). Both \(U_P,n_2\) fix \(S\). In particular, applying
\((M_uU_P)^{-1}\) to \(S\) gives \(S\) modulo
\(\pp_E^{h+v_ES}\) by the parenthesis on the right. As \(U_P\)
preserves the chain this gives \(u\in U_E^h\), without assuming
integrality of \(n_2\) in advance. Now \([M_u,U_P]\in\frP_2^{h+s_1+1}\). Thus \(U_P^{-1}n_2\) is \(E\)-linear modulo grade \(a\) and fixes \(S\), forcing it into \(K_a\). It follows that \(Z'\) is \(E\)-linear modulo grade \(a\), and \(Z'(1)=0\) gives \(Z'\in\frP_2^a\). Conversely these two bounds suffice: the zero-row matrix is a physical upper matrix times a conjugate of \(\diag(I,M_u)\) by that upper matrix, which is \(E\)-linear modulo grade \(s_1+1\). The remaining factor is ordinary.

In fact the ordinary row phase vanishes exactly. Its trace is obtained by contracting
\((I,D_1)x(-D_1,I)^t(M_tA_1)^{-1}Z\).
Commuting \(E_0\) with \(x\) on the first block column gives
\(x_{12}=A_1J_0,\ x_{22}=G+D_1J_0\), and on the second gives \((I,D_1)x(-D_1,I)^t=J_0 A_1\). The coefficient of \(Z\) thus has image in the first \(F\)-line, killed by \(Z\). This proves trace zero with arbitrary \(l\). The physical row volume is \(q^{-d}|\det g_{\rm test}|^{-1}\) by \(Z'(H_0)=-Sg_{\rm test}(x_1+x_2H_0)\) and \(Z'\in\frP_2^a\).

At \(u=1\) the remaining matrix in cyclic coordinates is \(Q_1=\left(\begin{smallmatrix}I&D_1\\0&n(P)\end{smallmatrix}\right)\), physical upper with character value \(\psi_F(2P)\). For \(u\in U_E^h\) the varying part after \(Q_1\) is \(I+X\) with \(X=Q_1^{-1}\diag(0,M_{u-1})Q_1\). It has an \(E\)-linear approximation by conjugating that diagonal with an integral \(E\)-linear approximation of \(Q_1\) in the scaled coordinates. Its determinant is \(u\) and its \(H_0\)-trace is \(\tr_F(G M_{u-1})\) on the quadratic line. The true \(x\)-trace has the identical value because
\begin{equation*}
\fitmath{.987\linewidth}{(Q_1xQ_1^{-1})_{22}
 =n(P)\bigl(G+D_1J_0-J_0D_1\bigr)n(-P)=G .}
\end{equation*}
The last equality follows from \((D_1)_{21}=P\) and \((D_1)_{11}-(D_1)_{22}=p_*P-P^2\). Thus the source variation is precisely \(\lambda_0(u)\), canceled by the test under \(\chi|_{U_E^h}=1\). The \(q^{a-h}\) dual unit cells and the direct cells have the same Haar volume. The test representation's scalar at \(-1\) cancels the JPSS sign. The centred result is
\begin{equation*}
\fitmath{.987\linewidth}{w_F(\Pi\times\tau)=
 \frac{\psi_K(2\varpi^{-a}l)}
 {\lambda_D(\varpi^{-2a}e)\,
 \lambda_T(\varpi^{-4a}N_{L/E}e')}.}
\end{equation*}
To compare with the arithmetic sum, here \(r=2h-1\) and \(b'=2h-a\).
On \(U_L^h\) the adapted character satisfies
\(\mu(1+y)=\psi_L^0(\zeta y)\) by the chosen restriction of
\(\lambda_0\) and the norm law for \(\lambda_T\).
Translation of \(v\) by \(1+y\) in \(G\) therefore multiplies the
summand by \(\psi_L^0(\zeta(v-1)y)\). As \(v_L(\zeta)=-r\)
and the additive conductor ideal is \(\pp_L\), summing over
\(y\in\pp_L^h/\pp_L^a\) leaves exactly
\(v\in U_L^h\). All these terms are one. Their number
\(q_K^{a-h}=q_K^{s_1/2}\) cancels the normalization.
Thus \(G=1\), and \(v_L(e')=s_1+2\) is even, so the unramified
test sign is positive. This proves the assertion for odd \(r\), including
the lower endpoint when \(a\) is odd. For equal traces \(l=0\) this also gives the
special value
\begin{equation*}
\fitmath{.987\linewidth}{\gamma_F(s,\Pi\times\tau,\psi_F)=\gamma_F(s,V\otimes T,\psi_F)
 =q^{2(m+r)(1/2-s)}
     \lambda_D(\varpi^{-2a}M)^{-1}
     \lambda_T\!\left(\frac{\varpi^{4a}}{N_{K/F}M}\right).}
\end{equation*}
\end{proof}

\begin{lemma}[The residual sign at even critical level]\label{calcs:C3.31}
Let \(r=2j\) with \(a\le r\le2a-2\). Use the adapted companion
and cyclic basis above, and put \(e_0=\varpi^{-2a}e\). After removal
of the common upper phase and the test field value, the compact
unit sum is
\[
             -\lambda_D(e_0)^{-1}G,
\]
where \(G\) is the normalized arithmetic unit sum written in the
form of Lemma~\ref{calcs:C3.27}. This holds also for \(k=\mathbf F_2\).
\end{lemma}
\begin{proof}
Let \(r=2j\), so \(h=j+1\). After the common change of companion
\(\chi|_{U_E^{j+1}}=1\). At an even critical level the simple character only prescribes \(\lambda_0\) on \(U_E^{j+1}\). Choose its extension on \(U_E^j\) to agree with \(\lambda_T^{-1}\) there. This changes the normalization of the finite operators below and is free since the simple-character subgroup begins at \(j+1\). Hence assume \(\chi|_{U_E^j}=1\). Write \(q=|k|,\ s_1=m-r\), and keep the genuine cyclic basis, the matrices \(Q_1,D_1,A_1\), the element \(C=B^r\zeta\) and the endpoints \(e_0=\varpi^{-2a}e,\ l_0=\varpi^{-2a}e'\). Now \(v_D(e)=s_1+2\) is odd and \(v_D(l)=s_1+1\). The split-to-cyclic basis change, \(U_P-I\), and \(D'-M_{\Tr C}\) have grade at least \(s_1\). For the last assertion use the same formulas for \(D_1,a_1\), with \(v_D(M)\ge s_1+3\). Since \(j+s_1\ge a\), the support argument is unchanged with \(j\) in place of the odd middle depth. The transverse row is exactly \(\frP_2^a\) and its phase is zero by \((I,D_1)x(-D_1,I)^t=J_0A_1\).

\proofstep{1}{Finite operators and the physical ordinary character}\hypertarget{proofstep:3088987}{}  In the genuine \(q\)-dimensional Heisenberg space define \(\mathcal T(X)\), \(X\in M_2(k)\), by dividing \(\Lambda(b_X)\), \(b_X=1+B^j\widetilde X\in U_{\mathfrak B}^j\), by \(\lambda_0(\det_E b_X)\psi_F(\tr_F((H-H_0)(b_X-1)))\). This is independent of the lift because \(2j+1>r\) and the same scalar formula holds on \(U_{\mathfrak B}^{j+1}\). In the basis \(1,C\) let \(M\) now denote multiplication by \(\xi=\bar C\), let \(\Psi\) be the residue character from \(\psi_0\), and set \(\mathcal B(X,Y)=\tr_k(MXY)\). Matrix trace here and below on \(M_2(k)\) is the ordinary two-dimensional matrix trace. Direct multiplication gives
\(\mathcal T(X)\mathcal T(Y)=\Psi(\mathcal B(X,Y))\mathcal T(X+Y).\)
For \(z\in k_2\), write \(m_z\) for multiplication by \(z\). Then \(\mathcal T(m_z)=\kappa(z)I\). Indeed this is the radical \(k_2\subset M_2(k)\), and \(U_L^j\subset U_D^j N_{a,K}\) acts by the true scalar. If \(v_z=1+B^j\widetilde z\), its value is
\(\kappa(z)=\lambda_I(v_z)/[\lambda_0(N_{L/E}v_z)\psi_L^0(\zeta(v_z-1))]\).

There is a trace check at this level that one cannot obtain from a strictly positive grade estimate alone. Suppose \(X_E\) is \(E\)-linear of grade \(j\) and \(X=gX_Eg^{-1}\) with \(g=1+Y,\ Y\in\frP^{s_1}\). Factor \(1+X\) through \(1+X_E\) and an ordinary element, as \(j+s_1\ge a\). In the \hyperlink{proofstep:3079350}{cyclic calculation} the scalar
formula for \(\Lambda(1+X)\) used a strict inequality at odd level.
Here the only possible additional phase of grade zero is, up to sign, \(\tr_F(H_0 X_E[Y,X_E])\). Indeed \(X-X_E=[Y,X_E]\) modulo grade \(j+s_1+1\); replacing \(H\) by \(H_0\) in this quadratic term costs grade at least \(s_1>0\), and \(2j+s_1=m\). The trace is exactly zero by cyclicity since \(H_0\) commutes with \(X_E\). Thus the formula for \(\Lambda(1+X)\) is the odd-level scalar formula multiplied by \(\mathcal T(\overline{B^{-j}X_E})\). This applies to the cyclic upper root and to \(Q_1^{-1}\diag(0,M_{u-1})Q_1\) by choosing their \(E\)-linear approximants by conjugation. In the latter case the trace against \(H\) cancels that against \(H_0\) by \((Q_1xQ_1^{-1})_{22}=G\), exactly as before.

Put \(\mathcal R=\Lambda(e_0^{-1})\). On the \(\mathcal T\)-operators it acts by \(X\mapsto M^{-1}XM\). For verification its \(E\)-linear approximant is \(c_* M_C^{-1}\), by \(c_* M_X(e_0)=M_C(I+l\,{\bf1}\otimes b_X)\). The two conjugations differ by an element of \(1+\frP^{s_1}\), covered by the preceding zero-trace calculation. The true conjugating field element commutes with \(H\); the approximant commutes with \(H_0\) and preserves the \(E\)-determinant. Thus there is no additional character on \(M_2(k)\). The angular part of \(e_0^{-1}\), after its true uniformizer and \(\pp_D\)-unit are removed, lies in \(k_2^\times\setminus k^\times\). This follows from the dominant term \(l\alpha\) of \(e\), whose normalized coefficient is regular. The missing Teichm\"uller character rule and scalar action on the other two factors therefore give the exact normalization
\(\tr\mathcal R=-\lambda_D(e_0)^{-1}\).

\proofstep{2}{The two residue variables}\hypertarget{proofstep:3092137}{}  We use the unit vector \(v\) on which \(\mathcal T(xE_{12})\) is one for all \(x\in k\). It exists and spans a line: this isotropic subgroup in \(M_2(k)/k_2\) has order \(q\), and conjugation by a complementary subgroup permutes its \(q\) characters transitively in a space of dimension \(q\). The compact coefficient against \(v\) gives the genuine physical Whittaker function, since the cyclic upper group on the compact intersection has precisely the indicated eigencharacter after the ordinary scalar is divided out. For \(i=v_E(t-1)\le j\) the same upper-root test at \(r-i\ge j\) excludes the cell, now using the eigenline also at \(i=j\). Thus the direct field units lie in \(U_E^{j+1}\). There the remaining operators are scalar and the direct integral is \(M_a q^{a-j-1}\). In the dual, \(u\in U_E^j\). On \(U_E^{j+1}\) the same cyclic trace gives scalar \(\lambda_0(u)\); on \(U_E^j/U_E^{j+1}\), with residue \(y\), the operator after this scalar is removed is \(\mathcal T(yP_0)\), where
\begin{equation*}
\fitmath{.987\linewidth}{t=\Tr_{k_2/k}\xi,\qquad
 P_0=n(t)^{-1}E_{22}n(t)=\begin{pmatrix}0&-t\\0&1\end{pmatrix}.}
\end{equation*}
Indeed the reduction of the scaled \(Q_1\) is \(n(t)\). The \(q^{a-j-1}\) unit cells in each residue fibre cancel those in the direct integral. The physical upper factor is still \(\psi_K(2\varpi^{-a}l)\), the test endpoint is still \(\lambda_T(\varpi^{4a}/N_{L/E}e')\), and the remaining multiplier is the sum of \(\langle\mathcal T(yP_0)\mathcal R v,v\rangle\) over \(y\in k\). The order of these two operators is fixed by extracting the true field element on the right.

\proofstep{3}{The finite trace identity}\hypertarget{proofstep:3093726}{}  The arithmetic unit sum after averaging over \(U_L^{j+1}/U_L^a\) is
\(G=q^{-1}\sum_{z\in k_2}\kappa(z)^{-1}\).
Indeed \(b'=2j+1-a\le j\). A translation by \(1+y\) of depth
\(j+1\) multiplies the summand at \(v\) by
\(\psi_L^0(\zeta(v-1)y)\) since \(\mu\) is ordinary there.
This leaves exactly \(v\in U_L^j\), including \(j=a-1\)
when the translation group is trivial and \(b'=j\).
The residual summand is \(\kappa(z)^{-1}\) by \(\chi|_{U_E^j}=1\).
The multiplier is \(q^{-s_1+2(a-j-1)}=q^{-1}\).

Let \(P_v=q^{-1}\sum_{x\in k}\mathcal T(xE_{12})\), the rank-one projection onto \(v\). For each \(x,y\) write \(W=xE_{12}+yP_0\) on \(k_2\) and let \(\sigma\) be the residue Frobenius. Decompose \(W=m_z+m_w\sigma\). Because \(W(1)=0\) and the characteristic is two, \(w=z\). Moreover \(y=\Tr(z)\) and \(x=\Tr(\xi z)\), from the traces of \(W,MW\), since semilinear endomorphisms have trace zero. This identifies \(k^2\) bijectively with \(k_2\). As \(E_{12}P_0=E_{12}\), the extra product phase in \(\mathcal T(xE_{12})\mathcal T(yP_0)\) is \(\Psi(xy)\). As \(\xi\notin k\), \(t=\xi+\xi^\sigma\ne0\). Put \(V_0=m_{z\xi/t}\sigma\). Conjugation by \(M^{-1}\) multiplies its semilinear coefficient by \(\xi^\sigma/\xi\), hence \(V_0-M^{-1}V_0M=m_z\sigma\). Conjugate \(\mathcal T(m_z)\mathcal R\) by \(\mathcal T(V_0)\) and take traces. Mixed linear-semilinear traces vanish, leaving
\begin{equation*}
\fitmath{.987\linewidth}{\frac{\tr(\mathcal T(W)\mathcal R)}{\tr\mathcal R}
   =\kappa(z)\Psi(\mathcal B(V_0,m_z\sigma))
   =\kappa(z)\Psi(tN_{k_2/k}z).}
\end{equation*}
Finally \(xy+tNz=\Tr(\xi z^2)\), and the multiplication law gives \(\kappa(z)^2=\Psi(\Tr(\xi z^2))\). Each trace with the product phase included is consequently \(\kappa(z)^{-1}\tr\mathcal R\). Summing and using the projection \(P_v\) yields
\begin{equation*}
\fitmath{.987\linewidth}{\sum_{y\in k}\langle\mathcal T(yP_0)\mathcal R v,v\rangle
  =\frac1q\sum_{x,y\in k}\tr
       (\mathcal T(xE_{12})\mathcal T(yP_0)\mathcal R)
  =-\lambda_D(e_0)^{-1}G .}
\end{equation*}
This proves the finite identity, including the case \(k=\mathbf F_2\).
\end{proof}

\begin{proof}[Conclusion of the proof of Proposition~\ref{calcs:C3.30}]
Suppose now that \(r\) is even. Use the adapted companion from
\hyperlink{proofstep:3077245}{Step~1}. Restoring the upper phase
and the test field value in Lemma~\ref{calcs:C3.31} gives
\[
 w_F(\Pi\times\tau)
  =-\frac{\psi_K(2\varpi^{-a}l)\,G}
         {\lambda_D(e_0)\,\lambda_T(\varpi^{-4a}N_{L/E}e')}.
\]
Since \(l_0=\varpi^{-2a}e'\) has odd valuation,
\(\lambda_{T,K}(-l_0)=-\lambda_T(\varpi^{-4a}N_{L/E}e')\).
Thus the sign from the finite trace is exactly the unramified sign
in the arithmetic expression of Lemma~\ref{calcs:C3.23}. Lemmas~\ref{calcs:C3.23} and~\ref{calcs:C3.28}
give the common conductor and trivial Euler factors, hence also the
spectral dependence. This
finishes the even case and hence the proof.
\end{proof}

\section{Critical defects and exhaustion at half-integral depth}\label{sec:end-C3}\runningguide{Part \thepart\quad\S\thesection\qquad Critical defects and exhaustion at half-integral depth}

We determine the sign at the critical defect by a finite norm
calculation. The comparison for the nonmaximizing tests then
allows us to check that the half-integral cases exhaust the
remaining inducing orbits.

\subsection{The finite norm identity and the signed comparison}

\begin{lemma}[The finite norm identity with a trace constraint]\label{calcs:C3.32}
Let \(R=\OO_E/\pp_E^D\), \(D\ge2\), and \(S=\OO_L/\pp_L^D\), where \(L/E\) is unramified quadratic. For a primitive additive character \(\psi\) of \(R\), \(\kappa\in R^\times\), \(\beta\in S\), and \(v\) modulo \(\pp_E^{D-1}\),
\[
 \sum_{\Tr z\equiv v}\psi\bigl(\kappa Nz+\Tr(\beta z)\bigr)
 =(-1)^D\psi(-N\beta/\kappa)
  \sum_{x+y\equiv v}\psi\bigl(\kappa xy+(\Tr\beta)y\bigr).
\]
The first sum is over \(z\in S\), the second over \(x,y\in R\), and both congruences are modulo \(\pp_E^{D-1}\).
\end{lemma}
\begin{proof}
Put \(Q=|k_E|\). Translate \(z\) by \(\bar\beta/\kappa\) on the left and \(x\) by \(\Tr(\beta)/\kappa\) on the right. The two trace constraints acquire the same shift. Expand either constraint by additive orthogonality. Each Fourier variable \(t\in\pp_E R\) contributes the same phase \(\psi(-t^2/\kappa)\) after translation on both sides. The unrestricted split sum is \(Q^D\), by first summing in \(y\). The unrestricted field norm sum is \((-1)^D Q^D\): summing its last digit forces the preceding residue of \(z\) to vanish by the nondegenerate residue trace pairing. This gives \(S_D=Q^2 S_{D-2}\); the initial values are \(S_0=1,\ S_1=-Q\), the latter by the \(Q+1\) preimages of each nonzero residue norm. This proves the identity also when \(Q=2\).

\end{proof}

\begin{lemma}[The conductor of a nonmaximizing same-Swan test]\label{calcs:C3.33}
Let \(a\le r\le2a-2\), and let a ramified quadratic test of Swan conductor \(m=2a-1\) have nonmaximizing polynomial defect \(d_1<2a-r+1\). For every compatible field label, the compact factor has Artin conductor \(8+2(4a-d_1)\), agreeing with the arithmetic conductor. Its central constant requires the separate dual-integral evaluation.
\end{lemma}
\begin{proof}
Let \(a\le r\le 2a-2\). Fix a maximizing polynomial \(g_0=X^2+p_0X+c_0\) with field \(E=F[B]\), and let \(g=X^2+p_TX+c_T\) be the polynomial for the opposite ordinary character of any ramified quadratic test of the same Swan conductor \(m=2a-1\). Write \(d_1=v_D(g(\alpha))<d_*=2a-r+1\). The residue field may have order two.

Keep the maximizing physical flag and its integral \(E\)-basis \(1,C\). Set \(H_0=\varpi^{-a}B,\ S=H_0 B^{-r}\); the third physical vector is \(SC=\varpi^{-2a}g_0(\alpha)\) in the true quartic space. On the first line let \(\ell_H\) extract the \(H_0\)-coefficient in \((1,H_0)\). In the common \(F\)-basis \((1,B)\) represent the test by the companion \(B_T\) of \(g\), so \(B_T(1)=B\). Both ramified field actions normalize the same period-two lattice chain. Indeed on the first two steps its lattices are \(\OO_F+\OO_F B\) and \(\pp_F+\OO_F B\), for either Eisenstein polynomial. With \(H_T=\varpi^{-a}B_T\) the companion identity is exact.
\begin{equation*}
\fitmath{.987\linewidth}{H_T-H_0=v\otimes\ell_H,\qquad v=\varpi^{-2a}\bigl((c_0-c_T)+(p_0-p_T)B\bigr),\qquad v_E(v)=d_1-4a.}
\end{equation*}
For the valuation, \((g_0-g)(\alpha)\) has valuation \(d_1\) because \(d_1<d_*\). Evaluating its affine polynomial at \(B\) preserves this valuation: the constant term has even valuation and the linear term has odd valuation. On the true compact \(N_a\)-weight take a Whittaker function \(W_0\) normalized by \(W_0(1)=1\), supported in \(U_4\mathcal J\), with right character \(n_E(x)\mapsto\psi_F(\ell_H(xS))\) for \(x\in\pp_E^b,\ b=r-a+1\). The existence argument above also follows by projecting a normalized true-weight function against this character on \(n_E(\pp_E^b)\). Its value at one survives by left Whittaker equivariance. The projection preserves the true weight: \(n_E(x)\) commutes with \(H_0\) and \([H-H_0,n_E(x)]\) has grade at least \(b-r=1-a\), trace-orthogonal to \(\frP^a\). The projecting group lies in \(\mathcal J\).

We use \(W(h)=W_0(hn_E(y))\) with \(yS=v\). In the ordinary integral this supplies precisely \(\psi_F(\ell_H(g_2v))\), where \(g_2\) is the integration variable. Modulo \(U_2\) the test support is \(g_2=M_t k\), \(t\in F[B_T]^\times,\ k\in K_a=1+\frP_2^a\). The fixed last covector forces lattice shift zero for the quartic compact factor, hence \(t\) is a unit. Comparing left and right upper characters before the shear shows that support requires \(\psi_F(\ell_H((g_2-1)z))=1\) for every \(z\in S\pp_E^b=\pp_E^{2-3a}\). The \(k-1\) error lies in \(\pp_E^{2-2a}\), on which \(\psi_F\ell_H\) is trivial. Multiplication by \(t-1\) sends the indicated full lattice onto the chain step of grade \(2-3a+v_{F[B_T]}(t-1)\). Since \(\psi_F\ell_H\) is nontrivial on grade \(1-2a\), this forces \(t\in U_{F[B_T]}^a\). Thus the ordinary integral is supported on \(U_2 K_a\). On \(K_a\), the rank-one companion identity cancels the two ordinary characters against the shear. The integral is exactly \(\psi_F(\ell_H(v))\vol((U_2\cap K_a)\backslash K_a)\), in particular nonzero and of determinant degree zero.

In the dual integral, the inverse first column of the physical matrix at which \(W_0\) is evaluated is \(SC-v=\varpi^{-2a}g(\alpha)\), independently of both the row variable and \(g_2\). Indeed the unsheared inverse column is the third physical basis vector, and the inverse shear subtracts \(yS=v\). In identifying the result, \(B\) on the first vector represents \(\alpha\) and the polynomial difference is affine. The physical upper group fixes the first vector. Every supporting compact factor therefore has chain shift \(4a-d_1\). Each chain step contributes two to the determinant valuation, hence the determinant valuation of the dual integration variable is \(-2(4a-d_1)\). The two Euler factors are one for supercuspidals of different ranks. The local functional equation and the nonzero ordinary integral force the exponent \(2(4a-d_1)\) for the character of conductor ideal \(\pp_F\). Adding the dimension eight gives the stated conductor, agreeing with the arithmetic calculation above. The constant at \(s=1/2\) requires the value of the dual integral. See \cite[Theorem~2.7]{JPSS}.
\end{proof}

\begin{lemma}[The signed comparison at defect two]\label{calcs:C3.36}
For \(a\le r\le2a-2\), every same-Swan ramified quadratic test of polynomial defect two has the full signed compact--arithmetic gamma-factor identity. The arithmetic unit sum has length zero, so the common factor is determined by the genuine field endpoints and additive phase.
\end{lemma}
\begin{proof}
Let \(a\le r\le2a-2,\ m=2a-1\), and suppose \(d_1=v_D(g_T(\alpha))=2\). For \(f(X)=X^2+pX+c,\ g_i(X)=X^2+p_iX+c_i\) with \(i=*,T\), take \(g_*\) maximizing and \(g_T\) the test. Put \(e_i=\varpi^{-2a}g_i(\alpha),\ E_T=F[B_T]\) and \(e'_T=\varpi^{-2a}(c_T-c+(p_T-p)B_T)\). The signed factor is
\begin{equation*}
\fitmath{.987\linewidth}{\gamma_F(s,\Pi\times\tau,\psi_F)=
 q^{\,4m(1/2-s)}
 \frac{\psi_K(2\varpi^{-a}(p_T-p))}
 {\lambda_D(e_T)\,\lambda_T(N_{KE_T/E_T}e'_T)}
 =\gamma_F(s,V\otimes T,\psi_F).}
\end{equation*}
Its conductor is \(8+4m\). Although only one defect appears in this statement, the proof treats every conductor and both parities of the critical level. In particular \(r=2a-2\) has \(d_*=3\), so this result and the maximizing comparison cover every ramified same-Swan quadratic test at that level.

\proofstep{1}{The true field endpoint}\hypertarget{proofstep:3104823}{}  Write \(b=m-r,\ k=a-b\), so \(1\le b\le a-1\), and use \(E=F[B]\) for \(g_*\), \(H_*=\varpi^{-a}B,\ H=\varpi^{-a}\alpha,\ S=H_*B^{-r}\). Choose a presentation compatible with the true relative unit character on \(U_L^{\lfloor r/2\rfloor+1}\) by the companion adjustment proved above. It preserves the representation and the defect two. We use the actual cyclic flag \((1,H,e_*,He_*)\), with the last \(F^2\)-plane expressed in \(E\)-coordinates by the scale \(S\). Its change from the integral \(E\)-line description has grade at least \(b\). In these coordinates \(\beta=M_H\) is lower Hessenberg in the physical flag, \(\gamma={\rm diag}(H_*,H_*)\) has \(\beta-\gamma\in\frP^{-r}\), and \(\beta_{21}=S\varpi^a b_B\) exactly.

Start with a normalized Whittaker coefficient from the genuine inducing fibre on \(U_4\widetilde J\). Its existence in this flag follows from the ordinary argument for maximizing tests: the diagonal upper blocks fix \(1,S\). On the integral \(E\)-cross upper subgroup in the simple-character range, the determinant is one and the recursive character is the trace against \(\beta\), by the choice of presentation. At even \(r\) the residual quotient of the upper intersection is the line \(k_F E_{12}\) in \(M_2(k_F)/k_2\). Each of its characters occurs in the genuine Heisenberg representation. On \(N_a\) the right character is \(\psi_\beta\). Average on the right against the primitive physical character of \(n_E(\pp_E^k)\). Left equivariance preserves the value one at identity. Since \(k-r=1-a\), the ordinary \(N_a\)-weight is preserved. The resulting coefficient \(W_P\) is supported in \(U_4D^\times U_{\mathfrak B}^kN_a\). Indeed \(D^\times\) is \(E\)-linear up to a relative error of grade \(b\), so this enlargement preserves \(U_{\mathfrak B}^k\) modulo \(N_a\). A compact factor fixing \(1\) belongs to \(U_{\mathfrak B}^kN_a\), since its field unit belongs to \(U_D^k\) and is \(E\)-linear modulo \(N_a\).

Multiplication \(T_D=M_{e_T}\) acts by \(\lambda_D(e_T)\) on the original fibre: \(v_D(e_T)=-2m\) and its normalized leading residue is in \(k_F^\times\), so \(e_T\in F^\times U_D^1\). The scalar survives the upper projection. To check this in the scaled cyclic coordinates, put \(s_1=\varpi^{-a}(p_T-p_*),\ s_0=\varpi^{-2a}(c_T-c_*),\ s_E=s_0+s_1H_*\). Its leading constant has grade \(-2m\). Since \(e_T=e_*+s_0+s_1H\) and \(v_D(e_*)=-(m+r)=-2m+b\), we have \(T_D=(I+Y)M_{s_E}\) with \(Y\in\frP^b\), where \(M_{s_E}\) acts on both lines. For \(A=n_E(x)-I,\ x\in\pp_E^k\), one has \(A^2=0,\ [\gamma,A]=[M_{s_E},A]=0\). With \(\delta=T_D A T_D^{-1}-A\), the group commutator is \(I+\delta-\delta A\in N_a\). Its linear \(\beta\)-trace on \(\delta\) is exactly zero, since \(T_D\) commutes with \(\beta\). In \({\rm tr}(\beta\delta A)\) the only potentially visible term is \({\rm tr}(\gamma[Y,A]A)=0\). Other terms have grades at least \(2k+b-r=2k+2b-m=1\). Thus right extraction of the endpoint on \(W_P\) is valid also at even critical level.

\proofstep{2}{Change from the maximizing to the test flag}\hypertarget{proofstep:3107888}{}  In unscaled \(F^2\)-blocks the change from the maximizing to the test cyclic flag \((1,H,e_T,He_T)\) is \(U=\left(\begin{smallmatrix}I&M_{s_E}\\0&b_s\end{smallmatrix}\right),\ b_s=n_F(s_1)=I+s_1E_{12}\). It is upper unipotent. We use \(W_P(U\,\cdot\, U^{-1})\). On the direct block its extra phase is \(\psi_F(\ell_H((1-g_2)s_E))\), where \(\ell_H=\varpi^a b_B\). The preceding general shear proof gives support \(U_2K_a\). Since the test discrepancy is \(-s_E\otimes\ell_H\), the integrand on \(K_a\) is one. Write \(M_0\) for its nonzero quotient volume.

For the dual put \(P_T=\varpi^{-a}{\rm Tr}_{K/F}(p_T-p),\ a_T=-N_{KE_T/E_T}(e'_T)\). In the test cyclic flag the matrix of \(T_D\) is \(\left(\begin{smallmatrix}0&A_T\\I&D_T\end{smallmatrix}\right)\), where \(A_T=M_{a_T}^{(T)}n_F(P_T)\), and \((D_T)_{21}=P_T\). These are the cyclic polynomial identities proved above, now applied to \(g_T\). Denote the unscaled dual matrix by \(Q(G,Z_0)=\left(\begin{smallmatrix}0&I\\G&Z_0\end{smallmatrix}\right)\), with \(Z_0(1)=0\). The first inverse column after changing flag is exactly \(e_T\). Extracting \(T_D^{-1}\) leaves a matrix fixing \(1\). For \(G=M_t^{(T)}k_0\), \(k_0\in K_a\), ordinary factors can be removed before extraction: put \(v=-s_E,\ z_1=(k_0-1)v\), and translate \(Z_0\) by \(M_t^{(T)}[(k_0-1)M_v-M_{z_1}b_s]\). Write \(Z_0'\) for the translated row. Its value at \(1\)
is zero since \(b_s(1)=1\) and \(M_v(1)=v\). In the coordinates
of Proposition~\ref{calcs:C3.30} this translation has Jacobian
one. More precisely, for \(T=M_t^{(T)}\) we have
\[
 Q(Tk_0,Z_0)U^{-1}
 =Q(T,Z_0')U^{-1} n_+(M_{z_1})\diag(k_0,I).
\]
Indeed the lower-right blocks agree by
\(Z_0'-TM_{s_E}+T M_{z_1}b_s=Z_0-Tk_0 M_{s_E}\).
After scaling the second plane the upper entry is \(z_1/S\).
The coefficient of \(k_0-I\) from this entry is
\(\ell_H((k_0-I)v)\), and the top diagonal contributes
\(\tr_F(H_*(k_0-I))\). Their sum is exactly the trace against
\(H_T=H_*+v\otimes\ell_H\). Since \(v_E(z_1/S)\ge k\), its character on \(W_P\) exactly cancels the ordinary test character. There remains one representative for each field coset \(t\bmod U_{E_T}^a\).

In the scaled maximizing coordinates the normalized matrix is
\begin{equation*}
\fitmath{.987\linewidth}{X(Z)=
 \begin{pmatrix}I&D\\ Z&H_u+ZD\end{pmatrix},\qquad
 D=(D_T-M_{s_E})b_s^{-1}M_S^{-1},\qquad
 H_u=M_SM_u^{(T)}n_F(P_T-s_1)M_S^{-1},\quad u=t a_T,\quad Z(1)=0.}
\end{equation*}
The leading part of \(D\) is an \(E\)-multiplier of grade \(-b\), nonzero on both input grades. Indeed \(M_{s_E}\) has grade \(-2m\), \(b_s-I\) has positive grade, and \(D_T\) has grade at least \(1-2m\). To check the last bound in the cyclic formula, put \(c'=\varpi^{-2a}(c_T-c),\ l'=\varpi^{-a}(p_T-p)\). The leading digit of \(c'\) is rational, so the trace in \(D_T\) kills its grade \(-2m\). The terms \(Nl'\) and \(P_T(\varpi^{-a}B_T)\) have grade at least \(1-2m\). The remaining \(E_{12}\) term has the same bound since the physical \(E_{12}=\varpi^a {\bf1}\otimes b_B\) has grade \(m\). Multiplication by \(S^{-1}\) completes the estimate.

\proofstep{3}{Field-unit support and lower-block congruences}\hypertarget{proofstep:3110511}{}  A supporting compact factor \(j\) for \(X(Z)\) fixes \(1\), hence is \(E\)-linear modulo \(\frP^a\) and belongs to \(U_{\mathfrak B}^kN_a\). The determinant forces \(u\) to be a test-field unit. The block \(j_{21}\) kills \(1\), hence belongs to \(\frP_2^a\). If \(n_2\) is the lower diagonal block of the left physical upper factor, \(H_u=n_2(j_{22}-j_{21}D)\). The parenthesis is identity modulo grade \(k\), \(H_u\) preserves the chain, and therefore \(n_2\) is integral. Thus \(Z=n_2j_{21}=z b_B\in\frP_2^a\). Put \(P=H_u+ZD,\ w=P^{-1}z,\ P_1=I-Dw b_B\). Block elimination gives an upper factor \(n(DP^{-1})\), a diagonal \({\rm diag}(P_1,P)\), and a right lower factor with entry \(w b_B\in\frP_2^a\). The diagonal remains in the support. Its compact \(11\)-factor fixes \(1\) and is \(E\)-linear modulo \(\frP_2^a\). Its determinant, also \(\det_F P_1=1-b_B(Dw)\), is one modulo \(\pp_E^a\). Right covariance for all \(n_E(x)\), \(x\in\pp_E^k\), gives \((1-b_B(Dw))P^{-1}S/S\equiv1\bmod\pp_E^a\), by the conductor \(r+1\) of \(x\mapsto\psi_F(\ell_H(xS))\). In particular \(P(S)\equiv S\bmod\pp_E^{a+v_ES}\).

\proofstep{4}{Cancellation of every shallow row digit}\hypertarget{proofstep:3111734}{}  Fix \(u\) for this calculation. Write \(Z^\#=H_u^{-1}Z=z^\# b_B\) and \(X(0)=\left(\begin{smallmatrix}I&D\\0&H_u\end{smallmatrix}\right)\). Then \(X(Z)=X(0)(I+Y_{Z^\#})\), where \(Y_V=(-D,I)^tV(I,D)\). Any two such \(Y\)'s multiply to zero. Their \(\beta\)-trace vanishes exactly. In fact the test cyclic identity gives
\((I,D)\beta(-D,I)^t=E_{12}A_T b_s^{-1}M_S^{-1}.\)
The image is the \(F\)-line spanned by \(1\), which every transverse row kills. For a row \(V\) of grade at least \(a+b\), let \(B_V\) have only the upper-right block \(-DVD\). Then \(K_V=(I-B_V)(I+Y_V)\in N_a\). The upper-root character cancels the ordinary trace of \(K_V-I\) at \(H_u=I\): the linear \(\beta\)-trace just computed is zero, and \(B_VY_V\) has diagonal grade at least \(2a\) and upper-right grade at least \(r+1\). The same holds after removing a fixed left physical upper factor.

Suppose a row has grade \(p=a+i\), \(0\le i<b\), and translate it by \(V\) of grade \(j=a+2b-1-i\), in the \(Z^\#\) coordinate. Moving \(B_V\) to the left and \(K_V\) to the right multiplies a nonzero coefficient by \(\psi_F(-{\rm tr}_F(\beta[B_V,Y_{Z^\#}]))\), apart from the upper phase evaluated on \(\varepsilon=H_u^{-1}S-S\). This is an identity also when \(Y_{Z^\#}\) itself is not integral. Indeed direct conjugation changes \(K_V-I\) by \(-[B_V,Y_{Z^\#}]+Y_{Z^\#}B_V(Y_{Z^\#}+Y_V)\). The commutator has diagonal grade \(m\) and upper-right grade at least \(r\), hence is in \(\frP^a\). The cubic terms gain at least \(p-b\ge1\) or \(j-b\ge a\) on those grades; their lower-left entries have grade at least \(m+p\). Thus conjugation still leaves a right ordinary element and the stated character.

The extra upper phase is trivial on support. We have \(\varepsilon=z^\# b_B(DS)+\delta\) with \(v_E(\delta)\ge a+v_E S\) by the preceding support congruence. Also \(v_E(b_B(Dz^\#))\ge a\), since \(w=z^\#/(1+b_B(Dz^\#))\) and \(1-b_B(Dw)\equiv1\bmod\pp_E^a\). Hence \(v_E b_B(D\varepsilon)\ge a+v_ES-b-1\). For \(V=v' b_B\) of grade \(j\), \(\ell_H(Dv')\) has valuation at least \(2a+j-b\). Their product in the upper phase \(\ell_H(-DVD\varepsilon)\) has valuation at least \(b-i>0\), using \(v_ES=-2m+b\).

To see nondegeneracy, write \(Z_*=z^\# b_B\). The two diagonal blocks of \([B_V,Y_{Z_*}]\) are
\[
                 -DVDZ_*,\qquad Z_*DVD .
\]
Number the input grades \(0,1\). A nonzero leading row \(Z^\#\) takes input \(1\) to parity \(1+p\), the perturbation \(V\) takes \(1\) to parity \(p\), and the leading multiplier of \(D\) shifts parity by \(b\). In the commutator exactly one diagonal entry contributes, \(11\) if \(p+b\) is even and \(22\) if it is odd. At grade \(m\), its trace against \(H_*\) is a nonzero residue scalar times the product of the two row digits. The upper-right entry at grade \(r\) has even output, killed on that grade by \(\beta_{21}=S\varpi^a b_B\). Thus summing the perturbation over its last digit kills the whole grade-\(p\) contribution, also over \(\mathbf F_2\). The formula applies on each contributing coset since the translation uses an upper factor and a right ordinary factor. Only \(Z\in\frP_2^{a+b}\) survives.

For these rows \(v_E(z)\ge a+b+1\). Now \(P(S)\equiv S\bmod\pp_E^{a+v_ES}\) and \(v_E b_B(DS)\ge v_ES-b-1\) imply \(H_u(S)/S\equiv1\bmod\pp_E^a\). Since \(n_F(P_T-s_1)\) fixes the first basis vector, \(u\in U_{E_T}^a\). Absorb this unit coset in the ordinary integration already performed. At \(u=1\), \(H_u\) is physical upper and fixes \(S\). Removing it leaves the constant row value calculated above on the entire deep lattice. The measure change is \(Z(H_*)=-S G(x_1+x_2H_*)\), with Jacobian \(q^{m+r+a}|\det G|\) in self-dual coordinates. A rank-one row of grade at least \(a+b\) has \(Z(H_*)\in\pp_E^{1-a+b}\), of coordinate volume \(q^{a-b}\). Thus the surviving row volume is \(q^{-m-r-b}|\det G|^{-1}=q^{-2m}|\det G|^{-1}\). Since \(v_F(\det G)=4m\), the functional equation yields \(q^{4m(1/2-s)}\) after division by \(M_0\). At the zero row the change of flag, the lower physical diagonal upper and the cross upper contribute respectively \(2s_1,\ P_T-s_1,\ P_T-s_1\) to the additive phase, totaling \(2P_T\). The test endpoint is \(a_T\), whose minus sign cancels the JPSS factor \(\omega_\tau(-1)^3\). The arithmetic equal-rank sum over \(K\) has length \(d_1-2=0\) and its unramified rectifier has even valuation. This proves the displayed signed equality.
\end{proof}

\begin{lemma}[The arithmetic correction at defect three]\label{calcs:C3.37}
For nonmaximizing defect three above the critical boundary, the arithmetic residue sum is a single explicitly determined fourth root of unity. It is obtained by evaluating the residual phase on the unique surviving trace coset and is independent of the chosen element of that coset.
\end{lemma}
\begin{proof}
Suppose \(d_1=3<d_*\) and \(r\ge a\). The arithmetic quadratic computation over \(K\) above has a residue sum of length one. In the present nonmaximizing case it is a single explicitly determined fourth root of unity. Write \(X=B_T,\ L_X=K E_T,\ \zeta=\varpi^{-a}(g_T-f)(X)/X\), with the difference of the two monic polynomials interpreted as affine. Put \(c_{\rm res}=\overline{\zeta X^{2a-2}}\). This belongs to \(k_F^\times\): the degree-three leading digit of \(g_T-f\) is that of the rational affine polynomial \(g_T-g_*\), because \(g_*-f\) has strictly larger valuation at \(X\). We use \(\psi_{L_X}^0=\psi_{E_T}^0\circ{\rm Tr}_{L_X/E_T}\), and let \(\bar\psi\) denote the nontrivial character of \(k_F\) given by \(\psi_{E_T}^0\).

For \(z\in k_2\) and any integral lift \(\tilde z\), set
\(\Phi(z)=\mu(1+X^{a-1}\tilde z)^{-1}\psi_{L_X}^0(\zeta X^{a-1}\tilde z)\), with the joint character \(\mu\) on the test torus. The ordinary restriction on \(U_{L_X}^{a}\) makes the expression independent of the lift. Multiplication of the two principal units gives
\begin{equation*}
\fitmath{.987\linewidth}{\Phi(z+t)=\Phi(z)\Phi(t)\,
 \bar\psi\!\left(c_{\rm res}{\rm Tr}_{k_2/k_F}(zt)\right).}
\end{equation*}
Indeed the cross term before taking its trace is \(\zeta X^{2a-2}\tilde z\tilde t/(1+X^{a-1}(\tilde z+\tilde t))\), whose residue is the one displayed. On \(k_F\subset k_2\) the bilinear term vanishes, so \(\Phi|_{k_F}\) is additive. There is a unique \(s_\mu\in k_F\) such that \(\Phi(t)=\bar\psi(-c_{\rm res}s_\mu t)\) for \(t\in k_F\). In the normalized arithmetic sum \(q^{-1}\sum_{z\in k_2}\Phi(z)\), averaging over a coset \(z+k_F\) kills it unless \({\rm Tr}_{k_2/k_F}z=s_\mu\). The kernel of this trace is \(k_F\), so exactly one coset remains, and the arithmetic correction is \(\Phi(z)\) for any one of its elements. The polarization law gives \(\Phi(z)^4=1\). The signed calculation below recovers this scalar from the compact integral.
\end{proof}

\subsection{Tests outside the maximum}

\begin{proposition}[All nonmaximizing same-Swan quadratic tests]\label{calcs:C3.38}
Let \(F/\mathbb Q_2\) be finite and \(K/F\) unramified quadratic.
Retain the genuine rational-leading quartic type \(\Pi\) and its
parameter candidate \(V={\rm Ind}_{W_K}^{W_F}R\). Suppose that
\(a\le r\le2a-2\). For every ramified quadratic test \(\tau\)
of Swan conductor \(m=2a-1\), with parameter \(T\), compatible
field label and nonmaximizing defect \(2\le d=d_1<d_*=2a-r+1\),
\[
 \begin{gathered}
 \gamma_F(s,\Pi\times\tau,\psi_F)=\gamma_F(s,V\otimes T,\psi_F),\\
 L_F(s)=1,\qquad a_F=8+2(4a-d).
 \end{gathered}
\]
The test polynomial may have a different trace from the maximizing
polynomial.
\end{proposition}
\begin{proof}
Together with the maximizing calculation and the case \(r<a\),
this comparison covers all ramified same-Swan tests in the quartic
family. Lemma~\ref{calcs:C3.36} treats defect two, the length-zero case.
For the other defects the remaining finite sum is generally
nonconstant.

We use \(b=m-r,\ t=d-2,\ c=b-t>0,\ p=a-t,\ k=a-c,\ j=\lceil r/2\rceil,\ h_0=\lfloor r/2\rfloor+1=a-\lfloor b/2\rfloor\). In particular \(p+k=r+1\). Let \(p_0=\max(p,h_0)\), \(R_0=2a-t-p_0\). Then \(p\le p_0\le R_0\le a\). If \(2t\le b\), then \(p_0=p,\ R_0=a\). Otherwise \(p_0=h_0\) and \(R_0=p+\lfloor b/2\rfloor\). The inequality \(R_0\ge h_0\) follows from \(t<b\), including odd \(b\).

Fix a maximizing rational companion \(B\) of \(g_*\) and its ordinary label \(\lambda_0\). Choose the written quartic coefficient compatible with the true relative character on \(U_L^{h_0}\), using the generator adjustment already proved in the inverse construction. Initially let \(B_T\) be any companion of the test \(g_T\), let \(E_T=F[B_T]\), let \(w=g_T-g_*\), and put \(Z=\varpi^{-a}w(B_T)/B_T\). Then \(v_{E_T}Z=-(2a-1-t)\). On \(U_{E_T}^p\) define \(\mu_0(u)=\lambda_0(M_u^{(T)})\lambda_T(u)\). Here and below \(\lambda_0\) denotes also its ordinary extension to \(E^\times K_a\). Indeed for \(u=u_0+u_1 B_T\), \(u^\flat=u_0+u_1B\), the difference of the two multipliers has chain grade at least \(2\lfloor p/2\rfloor+d-1\ge a\). Put \(\psi_T^0(z)=\psi_F(b_{B_T}(B_Tz))\). On \(U_{E_T}^a\), \(\mu_0(1+x)=\psi_T^0(Zx)\). Define on the full quotient
\[
 F_{\rm in}(u)=\mu_0(u)\psi_T^0(-Z(u-1)),\qquad
 u\in U_{E_T}^p/U_{E_T}^a .
\]
It descends by \(p+a=1-v_{E_T}(Z)\), including the product term in the unit law.

\proofstep{1}{Choosing the test representative}\hypertarget{proofstep:3121051}{}  We may and do arrange \(\mu_0(1+x)=\psi_T^0(Zx)\) on \(U_{E_T}^{R_0}\), preserving the test and all its labels. If \(R_0=a\) this already holds. Otherwise \(F_{\rm in}\) restricts to a character of \(U_{E_T}^{R_0}/U_{E_T}^a\), since \(2R_0\ge 2a-t\). In the common first \(F^2\)-plane let \(\ell_H=\varpi^a b_B\), \(H_T=\varpi^{-a}B_T\) and \(s_E=\varpi^{-2a}w(B)\). Replace \(H_T\) by \(H_T'=H_T+y\otimes\ell_H\), with \(v_{E_T}(y)\ge2-3a\). It has a normalized companion \(B_T'\) with \(B_T'-B_T\) of grade at least \(a+1\). Therefore \(F[B_T']^\times K_a=F[B_T]^\times K_a\): the two uniformizers differ multiplicatively by \(K_a\), as do corresponding integral units. The ordinary character on \(K_a\) is unchanged. We use the identical extended character on this group. Also \(s_E'=s_E-y\), and the change in the affine polynomial at \(\alpha\) has grade at least \(a+2>d\).

For \(u\in U_{E_T}^{R_0}\) identify \(u\) with \(u'=u_0+u_1B_T'\). The two multiplication matrices differ by grade at least \(a+R_0\), since \(2v_F(u_1)\ge R_0-1\). The change in the joint character is trivial, since the difference of the two opposite ordinary coefficients has grade \(t-m\) and \(a+R_0+t-m\ge1\). For the additive phase use
\[
 \psi_T^0(Z(u-1))=
 \psi_F\!\left(\ell_H((M_u^{(T)}-I)s_E)\right).
\]
Indeed \(w\) is affine, so \(w(B_T)\) and \(w(B)\) give the same first column. Applying the matrix error to \(s_E\) and then \(\ell_H\) costs at least \(a+R_0+t-m\) in \(E\)-valuation. Hence \(F_{\rm in}'(u')/F_{\rm in}(u)=\psi_F(\ell_H((M_u^{(T)}-I)y))\) exactly. The character \(\psi_F\ell_H\) has conductor ideal \(\pp_{E_T}^{2-2a}\). Multiplication followed by this character is a perfect pairing of fractional-ideal quotients, so \(y\in\pp_{E_T}^{2-3a}\) realizes every character of \(\pp_{E_T}^{R_0}/\pp_{E_T}^a\). The map \(u\mapsto u-1\) is additive there since \(2R_0\ge a\). Choose the inverse of the given character. This proves the claimed normalization. Below all endpoint values and polynomial coefficients use this representative.

\proofstep{2}{Dual integral as one field-unit average}\hypertarget{proofstep:3122984}{} 

We use the true cyclic flag, \(S=H_*B^{-r}\) with \(H_*=\varpi^{-a}B\), and the physical upper eigenvector of the true inducing fibre as in the defect-two proof. This vector is already a right eigenvector for \(n_E(\pp_E^j)\): in odd critical level this is in the scalar simple character, and in even critical level the genuine Heisenberg representation contains the required character of its upper isotropic line. Both assertions are in the true cyclic chart, whose change from the balanced two-line chart has grade \(b\). The projection at depth \(k\) preserves the scalar of
\(e_T=\varpi^{-2a}g_T(\alpha)\). Indeed put \(s_E=\varpi^{-2a}w(B)\),
of grade \(d-4a\). For each positive \(t\), \(T_D=M_{e_T}\) has the form \((I+Y)M_{s_E}\) with \(vY\ge c\) in the chain. Indeed \(e_*\) has relative grade \(b-t\) and replacing \(H\) by \(\gamma\) in the linear summand costs at least \(b\). The initial digit of \(e_T\) after division by the true uniformizer power is rational by the opposite parities of \(w(B)\), using that \(\alpha^2/\varpi\) has rational residue. The scalar action thus holds also at odd valuation.
For \(A=n_E(x)-I\) with \(v_E x\ge k\), \(A^2=0\) and \(A\) commutes
with \(\gamma\) and \(M_{s_E}\). Hence \([Y,A]\) has grade at least
\(c+k=a\). The trace of \(\beta(\Ad_{M_{e_T}}A-A)\)
vanishes because \(\beta\) commutes with \(M_{e_T}\), and
\(\tr(\gamma[Y,A]A)=0\) by cyclicity. The error grades
are \(2k+c-r=1+t\) and \(2k+2c-m=1\). As at defect two, averaging
retains \(W(1)=1\), the ordinary weight on \(N_a\) and the full
right scalar \(\lambda_D(e_T)\). If \(k\ge j\) use the original upper eigenvector itself, so its right covariance extends to all of \(n_E(\pp_E^j)\). Therefore in both the direct and dual support arguments the right upper depth is \(\min(k,j)\), whose complementary depth \(r+1-\min(k,j)\) is \(p_0\). Field extraction holds even for odd \(d\), by the true uniformizer scalar. The direct support is contained in \(U_{E_T}^{p_0}K_a\) modulo \(U_2\). Indeed for a unit \(u\) in the test field the upper law tests the full lattice
\((u-1)S\pp_E^{\min(k,j)}\) in the common chain, with
multiplication by \(u-1\) in \(E_T\). Its annihilation by
\(\psi_F\ell_H\) gives the bound \(p_0\), since
\(v_ES+r+1=1-m\). The \(K_a\) error is invisible by
\(a\ge p_0\). In the normalized flag the shear cross term on this support has
grade at least \(p_0+a+d-4a\ge1-m\), since \(p_0\ge a+2-d\).
It is killed by \(\psi_F\ell_H\), so the ordinary
\(K_a\)-cancellation is unchanged. In particular the allowed field cosets have the same quotient volume \(M_0\).

Write \(f(X)=X^2+p_DX+c_D\) for the polynomial over \(K\), to distinguish its linear coefficient from the depth \(p\). For the dual write \(P_T=\varpi^{-a}{\rm Tr}_{K/F}(p_T-p_D)\), \(s_1=\varpi^{-a}(p_T-p_*)\), \(a_T=-N_{KE_T/E_T}e_T'\), \(e_T'=\varpi^{-2a}(g_T-f)(B_T)\). After extraction of \(e_T^{-1}\) and elimination of the test \(K_a\) variable the block matrix of Lemma~\ref{calcs:C3.36} is
\begin{equation*}
\fitmath{.987\linewidth}{X_u(Z_1)=\begin{pmatrix}I&D\\ Z_1&H_u+Z_1D\end{pmatrix},
\quad H_u=M_SM_u^{(T)}J M_S^{-1},\quad J=n_F(P_T-s_1),\quad
D=(D_T-M_{s_E})\,n_F(-s_1) M_S^{-1}.}
\end{equation*}
Here \(u\) is the test-field unit after removing \(a_T^{-1}\), \(Z_1(1)=0\), and \(D_T\) is the lower-right block of multiplication by \(e_T\) in its own cyclic flag. The ordinary change of row uses a right upper of depth at least \(k\), since \(v_E(s_E/S)=-c\). The operator \(D\) has grade \(-c\) with invertible \(E\)-linear leading multiplier. To verify this, its leading term is \(-M_{s_E}M_S^{-1}\): the leading rational term of \(\varpi^{-2a}(g_T-f)\) is counted twice in its coefficient trace and disappears in the residue field. The remaining terms \(N(\varpi^{-a}(p_T-p_D))\) and the \(E_{12}\)-term in the formula for \(D_T\) have relative grade at least \(t\), and \(n_F(s_1)-I\) has grade at least \(t\). This gives the assertion for \(t\ge1\); \(t=0\) was checked separately. The estimates below do not distinguish the parity of \(c\).

We detail the adjustment of the transverse cancellation to this range. The normalized matrix fixes \(1\). Put \(i_0=\min(k,j)\).
After upper projection the compact factor is in
\(D^\times U_{\mathfrak B}^{i_0}N_a\), since the additional
right translates have that depth and \(i_0+b\ge a\) absorbs
the change of cyclic coordinates. The field factor must then
lie in \(U_D^{i_0}\) by evaluation on \(1\). Replacing its
uniformizer by \(B\) costs grade at least \(i_0+b\), so the
compact factor is \(E\)-linear modulo \(\frP^a\), with both
diagonal blocks congruent to the identity at least to depth
\(i_0\). Its \(21\)-entry kills \(1\) and hence lies in \(\frP_2^a\). As before \(u\) is a unit, the physical lower diagonal unipotent is integral, and \(Z_1=z b_B\in\frP_2^a\). Put \(P=H_u+Z_1D,\ z^\#=H_u^{-1}z,\ w_1=P^{-1}z\). Block elimination and the compact \(11\)-factor fixing \(1\) give \(1-b_B(Dw_1)\equiv1\bmod\pp_E^a\). The upper covariance just established gives \(P(S)\equiv S\bmod\pp_E^{p_0+v_ES}\). In the elimination the parenthesis \(j_{22}-j_{21}D\) is an integral unit because \(a-c=k\ge1\).

We use the notation \(Y_V=(-D,I)^t V(I,D)\) and \(B_V\) with sole upper block \(-DVD\). Then \(X_u(Z_1)=X_u(0)(I+Y_{z^\# b_B})\), distinct \(Y\)'s multiply to zero, and their \(\beta\)-trace is exactly zero by the cyclic identity \((I,D)\beta(-D,I)^t=E_{12}A_T n_F(-s_1)M_S^{-1}\). For a row of grade \(a+i,\ 0\le i<c\), perturb by a row \(V=v' b_B\) of grade \(w_V=a+2c-1-i\). The factor \(K_V=(I-B_V)(I+Y_V)\) is ordinary. Moving it to the right gives the same explicit conjugation difference \(-[B_V,Y]+Y B_V(Y+Y_V)\). Its leading diagonal grade is \(m\), and its upper-right grade is at least \(m-c=r+t\). The cubic errors gain at least \(a+i-c\ge1\) or \(w_V-c\ge a\). The nonzero diagonal digit is \(11\) if \(a+i+c\) is even and \(22\) otherwise, by the two parity tracks of the rank-one row. Its trace is a nonzero multiple of the product of the row residues. For \(t>0\) the entire upper-right term is invisible against \(\beta_{21}\) of grade \(-r\).

The extra phase from \(\epsilon=H_u^{-1}S-S\) vanishes on support. Indeed \(\epsilon=z^\# b_B(DS)+\delta\), \(v_E\delta\ge p_0+v_E S\), and \(v_E b_B(Dz^\#)\ge a\) as before. Thus \(v_E b_B(D\epsilon)\ge p+v_ES-c-1\). In the upper phase this is multiplied by \(\ell_H(Dv')\) of valuation at least \(2a+w_V-c\). Since \(v_ES=-2m+b\), the product has valuation at least \(c-i\ge1\). Orthogonality of the remaining diagonal pairing therefore removes every row grade from \(a\) to \(a+c-1\). For grades at least \(a+c\) the same phase bound is at least one. The zero linear trace and ordinary decomposition of \(I+Y_V\) give constant coefficient on this whole deep lattice, including when the coefficient at zero is zero. Its physical row volume is \(q^{-m-r-c}|\det G|^{-1}=q^{-(4a-d)}|\det G|^{-1}\). Finally \(v_E(z)\ge a+c+1\) on this lattice, hence \(P(S)\equiv S\) forces \(H_u(S)/S\equiv1\bmod\pp_E^{p_0}\). This is exactly \(u\in U_{E_T}^{p_0}\). These arguments account for the entire transverse integral.

\proofstep{3}{Scalar coefficients on the surviving units}\hypertarget{proofstep:3129503}{} 

Work in the unscaled cyclic first-plane basis \((1,H_*)\) and use \(J_0=E_{12}={\bf1}\otimes\ell_H\), \(L=(D_T-M_{s_E})n_F(-P_T)\), and \(\beta_{*,22}\) for the bottom diagonal block in the maximizing cyclic flag. At zero row the dual matrix is physical upper times \({\rm diag}(I,J^{-1}M_u^{(T)}J)\), in these unscaled blocks. Its cross phase relative to \(u=1\) is \(\psi_F(\ell_H(L(M_{u^{-1}}^{(T)}-I)1))\). In the direct integral the upper phase is \(\psi_F(-\ell_H((M_u^{(T)}-I)s_E))\). The relation between these two block coordinates is exact:
\(J\beta_{*,22}J^{-1}=H_T+J_0L.\)
Indeed conjugate \(\beta_*\) by the upper cyclic change of flag \(U\) from the defect-two calculation. The lower-left block is \(J_0\). In the test cyclic flag the lower-right block is \(H_T+D_TJ_0\), and the cyclic companion identity gives \(n_F(P_T)(H_T+D_TJ_0-J_0D_T)n_F(-P_T)=H_T\). Substitution gives the displayed equation.

For \(u\in U_{E_T}^{p_0}\) write \(X=M_u^{(T)}-I,\ X_0=M_{u^\flat}-I,\ E_0=X-X_0\in\frP_2^a\). The two diagonal elements have genuine scalar action on our vector. In fact \(p_0\ge h_0\) is the scalar simple-character depth, and the physical-to-true chart changes their linear approximation by grade at least \(p_0+b\ge a\). With the charts identified via \(S\), the same \(E\)-multiplier \(M_{u^\flat}\) approximates both blocks. Write the two scalars as \(\delta_{\rm in},\delta_{\rm out}\). They satisfy
\begin{equation*}
\fitmath{.987\linewidth}{\delta_{\rm in}(u)=\lambda_0(M_u^{(T)}),\qquad
 \frac{\delta_{\rm out}(u)}{\delta_{\rm in}(u)}
  =\psi_F\!\left({\rm tr}_F((J\beta_{*,22}J^{-1}-H_*)X)\right).}
\end{equation*}
Here are the nonlinear terms in this assertion. In the actual chart the recursive value on an \(E\)-linear \(I+X_0\) is the determinant label times the ordinary trace of \((\beta-\gamma)X_0\), with \(\gamma=H_* I\). The determinant is \(\lambda_0(u^\flat)\) for both embeddings. Transporting the linear approximation by a chart change of grade \(b\) changes the possible nonlinear ordinary trace by grade at least \(2p_0+b-m\ge1\). For the top block \(\beta_{*,11}=H_*\) exactly, so the ordinary multiplicative correction is that of the actual \(\lambda_0(M_u^{(T)})\). For the ratio put \(T_0=(I+X_0)^{-1}-I,\ J=I+N\). Then \(N^2=0\) and \(N\) has grade at least \(t\): \(\varpi^a(P_T-s_1)=(p_T-p_*)+{\rm Tr}_{K/F}(p_*-p_D)\) has doubled valuation at least \(d-1\). The error from replacing \(\beta_{*,22}\) by \(H_*\) in the nonlinear ordinary trace has grade at least \(p_0+a-r>0\). The only possible further term is \({\rm tr}(H_*T_0(J^{-1}XJ-X))\). Its component \({\rm tr}(H_*T_0[X_0,N])\) vanishes by cyclicity because \(H_*,T_0,X_0\) commute. The terms containing \([E_0,N]\) or \(NXN\) have grades at least \(p_0+a+t-m\ge1\) and \(2p_0+2t-m\ge1\). This verifies the stated identities on the full unit group in question for arbitrary labels. They survive any upper projection used above, since the diagonal's commutator with an upper input at the chosen depth has grade at least \(p_0+\min(k,j)=r+1\) in the cross block.

Let \(F_{\rm out}(u)\) be the normalized \(u\)-dependent dual summand, including \(\lambda_T(u)\) and divided by its value at \(u=1\). The ordinary rank-one identity \(H_T-H_*=-s_E\otimes\ell_H\), the preceding scalar ratio, and the two upper phases give
\begin{equation*}
\fitmath{.987\linewidth}{\frac{F_{\rm out}(u)}{F_{\rm in}(u)}
 =\psi_F\bigl(\ell_H(LX^2(M_u^{(T)})^{-1}1)\bigr).}
\end{equation*}
The multiplier to compare with \(L\) is \(M_s^{(T)}=M_{\varpi^{-2a}w(B_T)}^{(T)}\), with its indicated positive sign in characteristic zero. Put \(v_s=t+2-4a\). One has \(L-M_s^{(T)}\in\frP_2^{v_s+\min(t,b-t)}\). For details write \(l_T=\varpi^{-a}(p_T-p_D),\ c_T'=\varpi^{-2a}(c_T-c_D)\). In \(D_Tn_F(-P_T)\) the linear trace part is \({\rm Tr}c_T'+({\rm Tr}l_T)H_T=2M_s^{(T)}+\varpi^{-2a}{\rm Tr}(g_*-f)(B_T)\); the latter error has grade at least \(b+2-4a\). The term \(Nl_T\) has grade at least \(2t+2-4a\). The coefficient of \(E_{12}\) is \((\varpi^{-a}p_T)Nl_T-{\rm Tr}(c_T'l_T^\sigma)\), which has that same bound after multiplication by the grade-\(m\) operator \(E_{12}\). The difference between \(M_{s_E}\) and \(M_s^{(T)}\), and the additional factor from \(M_{s_E}n_F(-P_T)\), both have grade at least \(2t+2-4a\). Subtracting \(M_{s_E}n_F(-P_T)\) gives the asserted positive multiplier. In the displayed phase the error is invisible: its grade after evaluation is at least \(1+\min(2t,b)-2(a-p_0)\ge1\). The remaining phase is \(\psi_T^0(Z(u-1)^2/u)\). In particular the direct summand is \(F_{\rm in}(u)\) by the first scalar identity and the direct upper phase. As \(u+u^{-1}-2=(u-1)^2/u\), it follows that
\begin{equation*}
\fitmath{.987\linewidth}{F_{\rm out}(u)=F_{\rm in}(u^{-1})^{-1}
 \quad (u\in U_{E_T}^{p_0}).}
\end{equation*}
Define the rational quadratic correction on the adapted test by
\begin{equation*}
\fitmath{.987\linewidth}{G_F=q^{-t/2}\sum_{u\in U_{E_T}^p/U_{E_T}^a}
      \mu_0(u)^{-1}\psi_T^0(Z(u-1)).}
\end{equation*}
Average \(U^{R_0}/U^a\) in this full sum. By the test normalization the average vanishes unless \(u\in U^{p_0}\), since \(p_0+R_0=2a-t=1-v_{E_T}Z\). Thus the full sum equals its restriction to the actual contributing subgroup. Its normalized absolute value is one for unitary data: multiplying the variable by another unit gives an additive character in \(u-1\) with coefficient \(Z(v-1)\), whose sum on \(\pp^p/\pp^a\) vanishes unless \(v\in U^a\). Thus the two sums, after removing the common quotient volume and the dual endpoint and phase, are
\[
 \sum_{U^{p_0}/U^a} F_{\rm in}=q^{t/2}\overline{G_F},\qquad
 \sum_{U^{p_0}/U^a} F_{\rm out}=q^{t/2}G_F.
\]
The first is nonzero, and the ratio is \(G_F^2\). The determinant contribution from the row volume is \(q^{2(4a-d)(1/2-s)}\). The outer physical upper phases \(2s_1,\ P_T-s_1,\ P_T-s_1\) give \(\psi_F(2P_T)\). The test representation's sign at \(a_T\) cancels the local functional-equation sign. The resulting compact centred constant is
\begin{equation*}
\fitmath{.987\linewidth}{\frac{\psi_K(2\varpi^{-a}(p_T-p_D))}
 {\lambda_D(e_T)\lambda_T(N_{KE_T/E_T}e_T')}\,G_F^2.}
\end{equation*}
\proofstep{4}{Arithmetic comparison and the defect-three phase}\hypertarget{proofstep:3135500}{} 

Over \(KE_T/E_T\) the induction is unramified quadratic. Write \(\Delta=\varpi^{-a}(g_*-f)(B_T)/B_T\). The equal-rank formula already proved over \(K\) gives the arithmetic residue sum \(G_K\) on \(U_{KE_T}^p/U_{KE_T}^a\), with joint character \(\mu_G\) and additive coefficient \(Z+\Delta\). For \(v\in U_{KE_T}^{p_0}\) the exact transfer is
\(\mu_G(v)=\mu_0(Nv)\,\psi_T^0({\rm Tr}_{KE_T/E_T}(\Delta(v-1)))\).
To justify the norm here, write the matrix \(V_v=M_v^{(T)}\)
as \(W M_{v^\flat}\), with \(v^\flat=v_0+v_1B\) and
\(W\in N_{a,K}\) by \(p_0\ge p\). Let \(\sigma\) act on the
\(K\)-coefficients in the companion basis. Then
\[
 M_{Nv}^{(T)} M_{N_{L/E}v^\flat}^{-1}
 = V_v V_v^\sigma M_{N_{L/E}v^\flat}^{-1}
 = W M_{v^\flat} W^\sigma M_{v^\flat}^{-1}\in K_a .
\]
Here \(N\) on the test torus means \(N_{KE_T/E_T}\).
The last product is defined over \(F\) by the left side.
Since \(M_{v^\flat}\) commutes with \(H_*\), its ordinary
value is \(\psi_K(\tr_K(H_*(W-I)))\), the quadratic trace
error having grade \(2a-m=1\). This gives exactly the
norm law for the rational part. For the genuine relative character \(p_0\ge h_0\) places \(v^\flat\) in its ordinary range. Multiplication by its ordinary value on \(W\) gives the trace against \(\beta-\gamma\) on \(v-1\), since the cross term has grade at least \(a+p_0-r>0\). The rank-one companion difference evaluates this trace as the stated \(\Delta\)-term. This proves the transfer at every required depth.

On \(U^{R_0}\) this identity and the normalization of \(\mu_0\) give the character of \(Z+\Delta\) exactly, since the quadratic part of \(N(1+x)\) has grade \(2R_0\ge2a-t\). Averaging \(U^{R_0}/U^a\) in the actual \(K\)-sum therefore restricts it to \(U^{p_0}\). There the entire \(\Delta\)-term cancels, leaving the norm lift of the rational summand. The sum with the norm-lifted rational character over the whole \(U^p/U^a\) has the identical restriction by the same averaging. Thus the values of the relative field character at shallower units cause no loss in this adapted presentation.

For the sign use the common norm identity in the proof of Proposition~\ref{calcs:C3.18} with depths \(p,a\), character \(\mu_0^{-1}\) and additive character \(x\mapsto\psi_T^0(Zx)\) of conductor ideal \(\pp_{E_T}^{2a-t}\). Thus \(G_K=(-1)^{a-p}G_F^2=(-1)^dG_F^2\). The case \(p=a\) has both sums one. In the true test label over \(K\), the endpoint of valuation \(d-4a\) contributes the same unramified sign \((-1)^d\). They cancel. Together with the local equal-rank computation over \(K\) and the fourth power of \(\lambda_{K/F}\), this gives exactly the compact constant above. Unramified twists give the unrestricted normalization. Only strictly local quadratic comparisons and the local Rankin--Selberg functional equation enter. See \cite[Theorem~2.7]{JPSS}.

At defect three \(t=1,\ p_0=p=a-1\), so the original test can be used. Let \(Q(x)=F_{\rm in}(1+B_T^{a-1}\tilde x)^{-1}\) on \(k_F\) and let \(\bar\psi(x)=(-1)^{{\rm Tr}_{k_F/\mathbf F_2}(\omega x)}\) be the residue character induced by \(\psi_T^0\). With \(c_{\rm res}=\overline{Z B_T^{2a-2}}\), the polarization of \(Q\) is \(\bar\psi(c_{\rm res}xy)\). Put \(s_c=(\omega c_{\rm res})^{-1/2}\in k_F^\times\). Squaring \(q^{-1/2}\sum Q(x)\) and summing over the lines \(x+y=u\) leaves only \(u=s_c\), because \({\rm Tr}(\omega c_{\rm res}x^2)={\rm Tr}(\sqrt{\omega c_{\rm res}}\,x)\). Hence \(G_F^2=Q(s_c)\). Equivalently the earlier arithmetic function is \(\Phi(z)=Q({\rm Tr}\,z)\bar\psi(-c_{\rm res}Nz)\). On the surviving coset \(\Tr z=s_c\). The element \(z/s_c\) has trace one and lies outside \(k_F\). Its polynomial \(T^2+T+Nz/s_c^2\) is irreducible, so the absolute trace of \(Nz/s_c^2=\omega c_{\rm res}Nz\) is one. This gives norm factor \(-1\). The arithmetic residue sum is \(-Q(s_c)\); its odd field-endpoint rectifier gives the compensating minus sign. In particular the compact calculation recovers the actual fourth root even for odd residue degree and for \(k_F=\mathbf F_2\).
\end{proof}

\begin{lemma}[Support and signs in the same-Swan integral]\label{calcs:C3.39}
The cyclic Whittaker realization used in the same-Swan comparison has the stated support at every defect. At even critical level its residual trace is defined without division by two; in the remaining norm averaging, the unramified sign is \((-1)^d\), including odd defects.
\end{lemma}
\begin{proof}
\proofstep{1}{The sign at even critical level}\hypertarget{proofstep:3139520}{} We first treat even critical level.  In Lemma~\ref{calcs:C3.31}
the residual trace uses no division by two. For \(W=xE_{12}+yP_0=m_z+m_z\sigma\) the map \(z\mapsto(x,y)\) has coordinates \(\Tr(\xi z),\Tr z\), hence is invertible. The remaining commutator phase has coefficient \(\Tr(\xi^2)Nz/t=tNz\), with \(t=\Tr\xi\). Since \(xy+tNz=\Tr(\xi z^2)\), multiplication by that phase and the upper projection phase changes \(\kappa(z)\) to \(\kappa(z)^{-1}\). The minus comes solely from the missing character at the nonrational residue of the field endpoint. This is the unramified test correction at odd endpoint valuation. 

\proofstep{2}{Nonmaximizing tests}\hypertarget{proofstep:3140229}{}  In Proposition~\ref{calcs:C3.38} write
\(t=d-2,\ 0\le t<b,\ c=b-t,\ k=a-c\).
In the transverse calculation write \(s=a+i,\ w_V=a+2c-1-i\). The two leading diagonal products have grade \(s+w_V-2c=m\). On a graded piece the map \(z^\# b_B\) is supported on input parity one. Thus precisely one product survives, according as \(s+c\) is even or odd, with a nonzero scalar from each leading \(D\)-multiplier. In the upper-right product at grade \(m-c\) the surviving output parity is zero, so even at \(t=0\) it is killed by \(S\varpi^a b_B\). For the extra phase use \(w_1=z^\#/(1+b_B(Dz^\#))\). The determinant congruence gives \(v_E b_B(Dz^\#)\ge a\), and using \(p_0\ge p\) gives the total grade at least
\(p+v_ES-c-1+2a+w_V-c=c-i .\)
It is positive through \(i=c-1\). Deep translations start at \(w_V=a+c\), for which the same sum is one. These estimates justify cancellation on the whole shallow orbit of a nonzero summand and constancy on the deep lattice. Conversely the translation and its inverse preserve nonvanishing by the upper and right ordinary factors. The chart Jacobian is the one in defect two and the surviving volume is \(q^{-m-r-c}|\det G|^{-1}\), since \(m+r+c=4a-d\).

The unit transfer is the trace identity of Lemma~\ref{calcs:C3.27}
with \(l=p_T-p\). The arithmetic character is evaluated on the actual common subgroup. On the rational side the two approximation errors after conjugation and the last phase comparison have margins \(2p_0+b-m\ge1,\ 1+\min(2t,b)-2(a-p_0)\ge1\). In the averaging step the remaining norm increment has grade \(2R_0\ge 2a-t\). For \(t>0\) apply Step~1 of Proposition~\ref{calcs:C3.18} with
\(k=p=a-t,\ n=a\). Indeed the additive conductor grade is
\(2a-t=n+k\), and the normalization on \(U^a\) gives the
required inverse linear character. The unramified sign
is \((-1)^{n-k}=(-1)^t=(-1)^d\). For \(t=0\) both quotients are trivial. These checks use the stated cyclic Whittaker realization, the rank-two companion identity, the unequal-rank functional equation
over \(F\) and its equal-rank counterpart over \(K\).
\end{proof}

\begin{proposition}[Quadratic tests of unequal depth for rational-leading types]\label{calcs:C3.40}
For the genuine rational-leading quartic family with \(a\le r\le2a-2\), all quadratic tests of different depth have the full signed arithmetic factor and trivial Euler factor. The lower-depth formula uses the two norm-polynomial endpoints directly; at integral test depth \(h\ge a\), it uses the normalized quotient by the fourth power of the test factor.
\end{proposition}
\begin{proof}
Let \(a\le r\le 2a-2\), \(m=2a-1\), \(b=m-r\), and \(d_*=b+2\). Keep the quartic coefficient \(H=\varpi^{-a}\alpha\in D\), the genuine field label \(\lambda_D\), and \(V=\Ind_{W_K}^{W_F}R\) from the inverse construction. Give \(\psi_F\) conductor ideal \(\pp_F\), and write \(w\) for the factor at \(s=1/2\) for unitary data. For a quadratic test \(\tau\) let \(T\) be its locally constructed parameter, \(E_T\) its compact type field, \(C\) its full ordinary coefficient and \(\lambda_T\) its field label. In the unramified degree-two case choose a regular integral generator at depth zero. Put
\begin{equation*}
\fitmath{.987\linewidth}{g_C(H)=\prod_{\iota:E_T/F}(H+\iota C),\qquad
 f_H(C)=\prod_{\iota:D/F}(C+\iota H).}
\end{equation*}
The first product is in \(D^\times\) and the second in \(E_T^\times\). The notation means evaluation of a norm polynomial and does not require the fields to be disjoint. At unequal half-integral depths, or at integral test depth \(h<a\), one has
\begin{equation*}
\fitmath{.987\linewidth}{w_F(\Pi\times\tau)=w_F(V\otimes T)
=\frac{\psi_F(2\Tr_{D/F}H+4\Tr_{E_T/F}C)}
 {\lambda_D(g_C(H))\,\lambda_T(f_H(C))}.}
\end{equation*}
At integral test depth \(h\ge a\), including the first even middle layer, the formula is
\begin{equation*}
\fitmath{.987\linewidth}{\frac{w_F(\Pi\times\tau)}{w_F(\tau)^4}
=\frac{w_F(V\otimes T)}{w_F(T)^4}
=\frac{\psi_F(2\Tr_{D/F}H)}
 {\lambda_D(g_C(H))\,\lambda_T(f_H(C)/C^4)}.}
\end{equation*}
In both formulas both Euler factors are one. If \(t_\tau\) is the full depth of the test, the common Artin conductor is \(8+8\max(a-\tfrac12,t_\tau)\). Thus the full factor in this additive convention is the centred one times \(q^{8\max(a-1/2,t_\tau)(1/2-s)}\). Unramified shifts give the same assertions without a unitarity assumption.

\proofstep{1}{The smaller quadratic test}\hypertarget{proofstep:3144465}{} 

First suppose the test is twist-minimal of smaller depth. Write \(X=-\varpi^a C\) in the scaled cyclic basis \((1,X)\). For a ramified test of depth \(a_T-\tfrac12\) write \(X=\varpi^{a-a_T}X_0\) with \(X_0\) a uniformizer. For an unramified test of depth \(h\) write \(X=\varpi^{a-h}X_0\) with regular residue \(X_0\). In either case \(g_X(T)=N_{E_T/F}(T-X)\) has linear coefficient in \(\pp_F\) and constant coefficient in \(\pp_F^2\). Hence \(v_D(g_X(\alpha))=2\) and the residue of \(g_X(\alpha)/\varpi\) is the rational unit \(\overline{\alpha^2/\varpi}\). The polynomial identities and the quartic upper projection from the defect-two proof apply to this \(g_X\). Its verified support and row cancellation used its leading coefficient bounds and the true quartic flag. We give the extra argument required because the test uses a different lattice.

In its natural coordinates the test vector is the genuine compact Whittaker coefficient normalized at one. In the \((1,X)\) coordinates it has the required ordinary value at every \(k\) in the source quadratic chain group \(K_a\). In fact factor \(k=n(k_{12}/k_{22})l\) with \(l\) lower triangular and conjugate the latter by \(\diag(1,\varpi^{a-a_T})\), or by \(\diag(1,\varpi^{a-h})\) in the unramified case. The lower-left entry gains the displayed power. In the former case \(l\) is in the test representation's own ramified ordinary group. In the latter its diagonal increments and lower-left entry have valuations at least \(\lceil a/2\rceil\) and \(\lfloor a/2\rfloor+a-h\), both at least \(\lfloor h/2\rfloor+1\). For the finite cuspidal test \(l\) reduces to the identity. The error from the denominator \(k_{22}\) in the scaled upper phase has valuation at least \(a+1\), and the companion has first diagonal entry zero. Thus the ordinary value is precisely \(\psi_F(\tr(-\varpi^{-a}M_X(k-I)))\) with the test convention. Projection onto this right character keeps the value one. If the opposite Whittaker convention is used both ordinary characters invert.

The signed quadratic endpoint is \(a_g=-f_H(C)\). It has valuation \(2-4a\) in the unramified test field and twice that valuation in the ramified field. After an \(F^\times\)-scalar it is a unit of the order \(\OO_F[X]\), congruent to a scalar modulo the first grade of the quadratic chain. Indeed if \(f_A(T)=\det_F(T-\alpha)\), its constant coefficient has valuation two, the linear coefficient has valuation at least two, and the quadratic and cubic coefficients have valuation at least one. In the ramified case \(X=\varpi^{a-a_T}X_0\) and \(X_0^2\in\varpi\OO_{E_T}\). In the unramified case \(X=\varpi^{a-h}X_0\). Reduction by the quadratic polynomial of \(X\) therefore puts \(f_A(X)/\varpi^2\) in \(\OO_F[X]^\times\), with rational nonzero residue and nonconstant part in \(X\OO_F[X]\). It normalizes \(K_a\) and commutes with \(M_X\). Its genuine field eigenvalue survives the right projection. For even-level unramified tests this uses the scalar action of \(F^\times U_{E_T}^1\) from the type, and only this action is needed.

For completeness the restriction on the arbitrary dual variable comes from the source. Set \(E=F[B]\) for the maximizing companion, \(S=H_*B^{-r}\), and \(P_T,s_1\) as in the defect-two cyclic identities with \(g_T=g_X\). After extracting the true quartic endpoint, write the dual matrix as \(\left(\begin{smallmatrix}I&D_0\\ Z&H_G+ZD_0\end{smallmatrix}\right)\), where \(Z(1)=0\), \(D_0\) has grade \(-b\), and \(H_G=M_S G M_{a_g}^{(T)} n_F(P_T-s_1) M_S^{-1}\). For any supporting row, the compact factor fixes \(1\), its lower-left block \(j_{21}\) is in grade \(a\), and \(H_G=n_2(j_{22}-j_{21}D_0)\). The parenthesis is a chain unit congruent to one in grade \(a-b\). Thus the left physical \(N_2\) coset admits a representative with integral \(H_G\). Make that single change for \(G\) before the row integration. The resulting linear change on the row has determinant one.

The rank-one row cancellation already proved for defect two now applies to this arbitrary \(H_G\). The identity \(Y_V=(-D_0,I)^tV(I,D_0)\), the vanishing of its ordinary trace and the paired shallow digits depend only on the cyclic identity, the rational leading unit and the indicated support congruences. They leave precisely rows of grade at least \(a+b\). There \(P=H_G+ZD_0\equiv H_G\bmod\frP_2^a\). The supported diagonal has \(P=n_2'M_\zeta k_0\) with \(k_0\in K_a\) because \(j_{22}\) is \(E\)-linear modulo grade \(a\). The upper covariance gives \(P^{-1}(S)/S\in U_E^a\), and \(n_2'\) fixes \(S\). This forces \(\zeta\in U_E^a\), so \(G\in N_2 K_aM_{a_g}^{-1}\). For the direct integral remove the left cross upper
factor of \(U\diag(G,I)U^{-1}\). The last covector of
\(\diag(G,I)\) forces shift zero and absorbs the \(D\)-unit
modulo \(U_D^{a-b}\), by applying the fixed-covector identity
on both steps of the chain. The compact \(21\)-block is zero.
Its \(11\)-block is therefore an \(E\)-multiplier modulo
grade \(a\), so \(G=n_1 M_u k\) with \(u\in\OO_E^\times\),
\(k\in K_a\). For \(x\in\pp_E^{a-b}\) the right upper law
tests \(\psi_F(\ell_H((G-I)xS))\). The error from \(k-I\)
has grade at least \(a+(a-b)+v_ES=1-m\).
Thus \(u-1\) has grade at least \(a\), since the upper
character on \(E\) has conductor ideal \(\pp_E^{r+1}\)
and \(r+1-(a-b)=a\). This gives \(N_2 K_a\), with every
point present by the ordinary laws. Neither cut requires
the support of the test in its own torus coordinates.

On the dual coset use the ordinary row translation of the defect-two proof with \(t=a_g^{-1}\). It fixes \(Z(1)=0\), has Jacobian one, and extracts \(n_E((k-1)(-s_E)/S)\diag(k,I)\) for \(k\in K_a\), where the upper argument has grade at least \(a-b\). Its two characters cancel the projected test ordinary character. The surviving row has measure \(q^{-(4a-2)}|\det G|^{-1}\), and the direct and dual ordinary quotient volumes agree. The additive contributions are \(2s_1,P_T-s_1,P_T-s_1\), whose sum is \(2P_T=2\Tr_{D/F}H+4\Tr_{E_T/F}C\). The minus in \(a_g\) cancels the JPSS central sign. This proves the first compact formula for smaller minimal tests.

\proofstep{2}{The higher half-integral test}\hypertarget{proofstep:3150082}{} 

Let \(a_T>a\), \(u=a_T-a\), \(A=\varpi^{a_T}H=\varpi^u\alpha\), \(X=-\varpi^{a_T}C\) a uniformizer of the test representation's true ramified field, and \(Q=\varpi^{2u-1}g_*(\alpha)\). We use the true flag in the basis \(1,A,Q,AQ\). Its four lattice grades are \(0,2u+1,4u+b,6u+b+1\). These are split grades because the normalized critical digit of \(g_*(\alpha)\), at valuation \(b+2\), is outside \(k_F\) on its graded line. The differences from the auxiliary grades \(0,1,0,1\) are \(0,2u,4u+b,6u+b\), in increasing order. Hence each weakly lower entry in the auxiliary ideal of grade \(a_T\) belongs to the true ordinary subgroup of grade \(a\). The flag is the diagonal weighting by \(1,\varpi^{a_T},\varpi^{2a_T-1},\varpi^{3a_T-1}\) of the true Whittaker flag. It therefore supplies the normalized coefficient on upper roots as well.

Replace \(Q\) by \(Y=g_X(A)/\varpi\). Here \(Y=Q+u_0+u_1A\) with \(u_0,u_1\in\OO_F\), and \(AY=AQ+u_0 A+u_1(\varpi Y-p_X A-n_X)\) if \(g_X(T)=T^2+p_XT+n_X\). The upper unipotent change normalizes the alternating auxiliary order. On the latter ordinary group the upper/lower cross term in the trace has grade at least \(2a_T+1\) before applying \(\psi_{a_T}\). Thus projection onto its trace character retains the true vector's value one. Multiplication by \(Y\) is a chain unit there and belongs to \((n_X/\varpi)U_D^1\) in the field. To see chain integrality, \(A\) permutes the alternating written pairs in degree at least one, as follows by reducing its fourth power by its characteristic polynomial. The coefficient of \(T^{4-i}\) has valuation at least \(\lceil i(2u+1)/2\rceil\). Then \(Y\) is integral and its determinant is a unit since \(v_D(Y)=0\). It commutes with \(A\), so projection preserves its true field scalar.

Apply the higher-test calculation of Lemma~\ref{calcs:C3.2}
with \(c=a_T\), using the newly projected ordinary character.
It uses the test in its own chain and the source eigenvalue at
\(Y\). Put \(f_A(T)=\det_F(T-A)\), \(C'=-M_{f_A(X)/\varpi^2}\).
The last-row cut gives \(N_2 K_{a_T}\) directly and the inverse
first-column cut gives \(N_2 K_{a_T}(C')^{-1}\) in the dual.
The column box is
\(\pp_F^{\lfloor a_T/2\rfloor+1}\oplus\pp_F^{\lceil a_T/2\rceil}\),
of volume one for \(\psi_F(\varpi^{-a_T}\,\cdot)\).
Right translation identifies the two quotient volumes. Polynomial division and cancellation of the negative test endpoint give the stated first formula with exponent \(4(2a_T-1)\) in the full factor.

\proofstep{3}{Higher integral tests and arithmetic comparison}\hypertarget{proofstep:3152400}{} 

For integral test depth \(h\ge a\), put \(u=h-a\), \(A=\varpi^hH\), \(X=-\varpi^h C\), and \(g_u(Z)=\varpi^{2u}g_*(Z/\varpi^u)\). In the true flag \(1,A,g_u(A),Ag_u(A)\) the split chain grades are \(0,2u+1,4u+b+2,6u+b+3\). The change to ordinary powers is upper unipotent and the identity modulo \(\varpi\). In these coordinates \(A\) and the quartic nilpotent reference have the same reduction \(J_4\). Put \(\ell=\lceil h/2\rceil\). After conjugating a matrix in \(1+\varpi^\ell M_4(\OO_F)\) into the true flag, factor it as \(UL\) with \(U\) upper unipotent and \(L\) weakly lower. Each entry of \(L-I\) has true grade at least \(2\ell\ge a\). The raw vector therefore has its ordinary trace value on \(L\). Dividing by the linear trace on \(UL-I\) leaves \(\psi_h(-\tr(A(U-I)(L-I)))\). This is one for \(2\ell>h\) and depends only on \(\bar A=J_4\) when \(2\ell=h\). This proves equality of the full middle coefficient in the two quartic integrals, including \(h=a\) even.

In the fixed-test comparison of Proposition~\ref{calcs:C3.3} the source endpoint \(g_X(A)\in N_{E_T/F}(X)U_D^1\) is extracted on each raw vector before upper averaging. For the test the relative endpoint \(\det(X-A)/X^4\), meaning evaluation of the characteristic polynomial of \(A\) at \(X\), is in \(1+\varpi\OO_F[X]\). It commutes with the test companion. Its commutator with an upper matrix of depth \(\ell\) is ordinary, the linear trace is zero by cyclicity, and the error has valuation at least \(2\ell+1>h\). Thus it preserves the test representation's middle projection. The same verification works with \(X=x+\varpi^{h-s}X_0\) for a dominant scalar twist of a minimal test. Here \(s\) is the ceiling of the minimal depth, so \(s=a_T\) at depth \(a_T-\tfrac12\) and the diagonal weight is integral even when \(s=h\). For the quadratic projection use Lemma~\ref{calcs:C2.22}
and Proposition~\ref{calcs:C2.24}. After the upper shear and
diagonal weighting, the lower factor has diagonal and lower
bounds \(b_1=\lfloor h/2\rfloor+1\) and \(b_1+h-s\).
For a ramified minimum these reach \(\lceil s/2\rceil\)
and \(\lfloor s/2\rfloor\), also when \(s=h\). For an
unramified minimum both reach \(\lfloor s/2\rfloor+1\).
The determinant twist is linear there since \(2b_1>h\). The reference has four trivial inducing characters, so its factor is \(w_F(\tau)^4\). Both absolute negative test endpoints have the same central sign. Changing back from \(\psi_h\) cancels \(\lambda_D(\varpi^{2h})\) and leaves the second formula.

For a lower dominant scalar on a ramified test write \(\tau=\chi\tau_0\) and \(\Sw(\chi)<a\). Move \(\chi\) to the source. Its coefficient \(c\) changes \(\alpha\) to \(\alpha'=\alpha+\varpi^a c\) and \(g_*(Z)\) to \(g_*(Z-\varpi^ac)\). The maximizing value, its critical level, the field and the chain agree with the original data. On \(N_a\) the principal minors of degree \(i\ge2\) have valuation at least \(\lceil ia/2\rceil\ge a\). Thus the new ordinary coefficient is \(H+c\), and its genuine field label is \(\lambda_D(\chi\circ N_{D/F})\). The same scalar shift of the quadratic type over \(K\) gives the twist of \(V\). Returning the twist to the test gives \(\lambda_T=\lambda_{\tau_0}(\chi\circ N_{E_T/F})\) and \(C=c+C_0\) by the equality of the iterated norms. In the unramified inducing case one can equally use this shift for any lower dominant scalar, treating the residual minimal datum or a tame character.

Over \(K\), a ramified test uses Proposition~\ref{calcs:A2.8}
on the full restricted parameter. Restriction preserves the odd
minimal depth numerator by Proposition~\ref{prop:tamelabel}.
The minimal depths are distinct, or the transferred scalar
has strictly larger depth than either core. For unequal
half-integral depths the field endpoints have valuation
\(-4\max(m/2,t_\tau)\) in their respective ramified fields,
by taking the norm of the dominant term. Thus the sign
\((-1)^{v}\) of the unramified quadratic lift is one. The two iterated norms give \(g_C(H),f_H(C)\), and trace transitivity gives the displayed numerator. For a higher integral scalar-dominant ramified test the relative endpoint norms to \(f_H(C)/C^4\), which has valuation zero. The unramified restriction of its standard factor satisfies \(w_K(T|_{W_K})^2=w_F(T)^4\), by rank-one unramified twisting and induction applied to \(T\oplus T\otimes\omega_{K/F}\). For an unramified-field test \(T=\Ind_{W_K}^{W_F}\eta\), apply instead the two local standard formulas to \(R\eta\) and \(R\eta^\sigma\). The two inducing constants occur to total even fourth power. The product gives the same endpoints, since \(\eta\) agrees with the true field scalar on the principal relative endpoint and on the even-valuation lower endpoint in \(F^\times U_K^1\). Different breaks give the stated single tensor break and the conductor. The compact exponents and trivial Euler factors also follow from the corresponding quotient integrals and cuspidality.

Combining these comparisons with the same-depth theorem and the rank-one results proves every required test for the rational-leading genuine quartic family, for every allowed \(a,r\), field label and scalar twist. The explicit rank-two inverse over \(K\) supplies the two-sided correspondence on the specified types. Local multiplicativity treats nonsupercuspidal generic tests, and the rank-four local converse theorem gives uniqueness of the linear-group representation. See \cite[\S\S2, 8]{JPSS} and \cite[Theorem~1.3]{JL}.

For the genuine dyadic quartic defining-field family with rational leading residue the correspondence now holds throughout \(1\le r\le2a-2\), with the explicit inverse over the unramified quadratic field and all compatible field labels. This includes rank-one factors and every rank-two test. At matched half-integral depth the minimum Artin conductor
is \(8+2(m+r)\). For \(r\ge a\) a nonmaximizing test of
polynomial defect \(2\le d<2a-r+1\) has conductor \(8+2(4a-d)\)
by Proposition~\ref{calcs:C3.38}. For \(r<a\) one must also
read the label. In the common ordinary group the conductor
is \(8+2(m+\max(r,h))\), where \(h\) is the height of the
character change on the approximating field. Indeed its norm
pullback is invariant under \(\sigma\), while
\(\vartheta/\vartheta^\sigma\) still has height \(r\).
Thus no cancellation at \(h=r\) is possible. For a different
ordinary character the conductor is \(8+2(m+h_y)\), with
the shear height of Lemma~\ref{calcs:C3.14}, by
Lemmas~\ref{calcs:C3.16} and~\ref{calcs:C3.17} and
Proposition~\ref{calcs:C3.18}. At other test depths the conductor is \(8+8\max(a-\tfrac12,t_\tau)\). Both Euler factors are one in each quadratic comparison. The genuine Heisenberg sign at even level, the fourth root at defect three and the relative phase for higher integral tests are all retained by the comparison.

The construction uses the scalar-factor and local-converse strategy of the \(\GL_3\) manuscript. The rank-two tests use the companion-matrix support calculation developed in the equal-characteristic \(\GL_4\) work. The shifted quadratic sum, the finite Green comparison for a repeated type, and the calculation at the positive critical level supply the new dyadic steps. For restrictions of odd-Swan quadratic parameters we use
Proposition~\ref{prop:tamelabel}, including the valuation
character, and for unramified quadratic inductions we use
the explicit rank-two construction. The signed quadratic
comparison here is over the unramified quadratic field \(K\).
It contains the cube roots of unity since \(3\mid q^2-1\).
Over \(K\) a splitting cubic for a primitive quadratic is
cyclic, whether unramified or totally ramified. In the latter
case one can absorb the principal unit in the cube of a
uniformizer by Hensel's lemma, and all three conjugates
then lie in the field. The compositum for two inputs can
have degree nine, as allowed in Proposition~\ref{calcs:A2.4}.
For the squares over \(F\) use
Propositions~\ref{calcs:A2.5} and~\ref{calcs:A2.6}.
In particular the restriction of a wild rank-four tensor of
Swan \(b\) without inertia invariants gives \((-1)^b\)
times the square of its centred factor, by unramified twisting
and induction. The same sign on the compact side is needed
before cancelling it.
\end{proof}

\subsection{Exhaustion at half-integral depth}

\begin{proposition}[Exhaustion of the sector with two unramified self-twists]\label{calcs:C3.42}\label{calc:267d}
For every finite extension \(F/\mathbf Q_2\), the constructions and comparisons give a bijection between all irreducible quartic Weil parameters and quartic supercuspidals with exactly two unramified self-twists. This includes every half-integral twist-minimal type, as well as the integral-minimum sector, and preserves the central character and rank-one and rank-two local factors.
\end{proposition}
\begin{proof}
Proposition~\ref{calcs:C2.25}
settles the integral minima. For a half-integral minimum write the depth
as \(m/2\), with \(m=2a-1\), and let \(K/F\) be unramified quadratic
with involution \(\sigma\). Write \(\frP_K\) for the radical of the
period-two order over \(K\).

\proofstep{1}{The two classifications at a half-integral minimum}\hypertarget{proofstep:3160132}{}
Propositions~\ref{prop:inertia} and~\ref{prop:quartic-automorphic-self-twists}
give the two starting data independently. On the Weil side we have the orbit
of a quadratic \(R\) over \(K\) with irreducible inertia.
On the linear-group side the maximal simple stratum has period two and level \(m\). Its field \(P_0=F[H]\) has ramification index two and degree dividing four. If quadratic, it gives the repeated type. Its full finite cuspidal label and scalar at a field uniformizer were normalized in Proposition~\ref{calcs:C3.5}. Otherwise \(P_0\) contains \(K\) and \(X=\varpi^aH\) is a uniformizer with polynomial \(f(Z)=Z^2+pZ+c\) over \(K\). The nonscalar square case is already exhausted. In the rational square case put
\(j=\min\{2v_K(p-p^\sigma),\ 2v_K(c-c^\sigma)-1\}.\)
The commutator calculation gives \(k_0(H)=j-2a<0\), so \(1\le r=2a-j\le2a-2\). This is precisely the entire range of the genuine quartic comparison.

For a direct check of the critical exponent write an integral endomorphism as the sum of its \(K\)-linear and \(\sigma\)-semilinear parts in the companion basis. This decomposition respects chain grades, by the unramified integral trace pairing (equivalently the two basis maps \(1,\sigma\) of \(\End_{\OO_F}(\OO_K)\) over \(\OO_K\)). On the linear part commuting with \(X\) to grade \(>1\) forces the two graded scalars to agree, hence puts the element in \(\OO_{P_0}+\frP\). On the semilinear part \(U\sigma\), the relation \(XU-UX^\sigma\in\frP^b,\ b>1\), forces the two leading graded maps either both to vanish or both to be invertible, since \(X,X^\sigma\) shift both grades isomorphically. In the latter case \(U\) is a chain unit. Applying \(f^\sigma\) gives \(f^\sigma(X)U\in\frP^{b+1}\) by the quadratic identity and \(v_Kp\ge1\). Its exact grade is \(j+1\), the two terms having opposite parities. Thus \(b\le j\), attained by \(U=1\) in the companion basis because the changed last column has grade \(j\). For \(j=1\) attainment still follows directly. This proves \(k_0(H)=j-2a\), including both parities. In the rational square case \(j\ge2\), since \(c/\varpi\) has rational residue. At \(a=1\) there is consequently no genuine quartic of rational square in this branch.

Conversely Clifford theory gives \(V=\Ind_{W_K}^{W_F}R\), with \(R\) irreducible on inertia and \(R^\sigma\not\simeq R\). Its break \(m/2\) is already minimal under \(K\)-character twists because characters have integral breaks. The local quadratic correspondence gives the odd minimal type with uniformizer \(X\), coefficient \(\varpi^{-a}X\) and character \(\lambda_I\) on \(I=K[X]^\times N_{a,K}\), where \(N_{a,K}=1+\frP_K^a\). We use the same polynomial and \(j\), allowing infinity. A nonscalar square is covered directly. For a rational square with \(j\le a\), the coefficient generates a quartic over \(F\), and Proposition~\ref{calcs:C3.26} applies.

Suppose \(j\ge a+1\), including infinity. In the basis \((1,X)\) choose an Eisenstein companion \(B\) over \(F\) matching both coefficients up to their first nonrational digits, so \(X-B\in\frP_K^{a+1}\). For infinity take \(B=X\). Write \(E=F[B]\), \(L=K[B]\). Substitution in \(u+vX\) costs relative grade at least \(a\), since the two summands have opposite valuation parity. Hence
\begin{equation*}
\fitmath{.987\linewidth}{I=L^\times N_{a,K},\qquad
 \varpi^{-a}(X-B)\in\frP_K^{1-a}.}
\end{equation*}
Trace duality gives the same ordinary character on \(N_{a,K}\). We use the restriction of \(\lambda_I\) to \(L^\times\), retaining its value on \(B\).

Choose \(\lambda_0\) on \(E^\times\) agreeing on \(U_E^a\) with the ordinary character for \(\varpi^{-a}B\). Put \(\delta_L(z)=(-1)^{v_L(z)}\) and
\begin{equation*}
\fitmath{.987\linewidth}{\vartheta=\lambda_I|_{L^\times}/\bigl(\delta_L(\lambda_0\circ N_{L/E})\bigr).}
\end{equation*}
Trace transitivity gives \(\vartheta|_{U_L^a}=1\), as the quadratic error in the norm has valuation at least \(2a>m\). The character \(\vartheta\) is not \(\sigma\)-invariant. Otherwise the entire quadratic type in the companion basis of \(B\) would be invariant, contradicting regularity of \(R\). Whenever its top positive digit is scalar, absorb that digit into \(\lambda_0\) by an \(E\)-character of the same height. Indeed the unramified norm induces the residue trace on that grade, and the trace pairing identifies the pullbacks with exactly the scalar digits. This preserves the ordinary restriction and regularity and strictly lowers the height. If the final height is positive then
\(0<r=\Sw(\vartheta)=\Sw(\vartheta/\vartheta^\sigma)<a\).
This is precisely the hypothesis of the inverse for \(r<a\).

Otherwise \(\vartheta\) is regular tame. It equals \(\eta\circ N_{L/K}\) for a regular tame character of \(K^\times\), since on residues the norm is squaring and \(N_{L/K}B\) is a uniformizer of \(K\). By the proved local unramified lifting formula, \(R=T_0|_{W_K}\otimes\eta\), where \(T_0\) corresponds to the quadratic type over \(F\) with field character \(\lambda_0\). Thus \(V=T_0\otimes\Ind_{W_K}^{W_F}\eta\) lies in the repeated class. To obtain exactly the normalization there, absorb a tame character of \(F^\times\) into \(T_0\) and remove its norm pullback from \(\eta\). Choose its residue character by taking the unique square root of the restriction to \(k^\times\) and its uniformizer value by a square root of \(\eta(\varpi)\). Then \(\eta\) is trivial on \(k^\times\) and on \(\varpi\), with regularity unchanged. This also covers \(a=1\).

For uniqueness in the union, local converse with the proved factors identifies the compact representation for a fixed parameter. In the reverse direction use conjugacy of extended maximal simple types. Modulo its largest normal pro-\(2\) subgroup the compact part has quotient \(\GL_2(k)\) in the repeated class and \(k_2^\times\) in the quartic field class, which distinguishes them even for \(q=2\). The repeated inverse is already proved. In every quartic field case the Teichm\"uller complement is unique up to pro-\(2\) conjugacy. Its centralizer in the extended group recovers \(I\). The one-dimensional restriction or the unique missing weight rule recovers its character, uniformly across all critical levels. This determines \(R\) up to \(\sigma\).

Finally if two half-integral minimizing representatives are related by a scalar twist, that twist has height \(<a\) by the standard conductor formula. It therefore preserves the minimum on the arithmetic side as well. For any such twist the two constructions give the same compact representation by transferring the scalar to the tests and using local converse. Since the map on minimal classes is already bijective, its inverse has the same covariance. Transfer of arbitrary twists now completes the correspondence on this sector.

\proofstep{2}{Inverse at a rational leading square}\hypertarget{proofstep:3168640}{}  We check the Frobenius orbit directly on the ordinary quadratic type. We use \(v_K(\varpi)=1\), \(m=2a-1,\ c_*=\lfloor m/4\rfloor\). For \(H=\varpi^{-a}X\) and a character \(\chi\) of \(K^\times\)
of height at most \(c_*\), the low ordinary ratio is
\[
 \frac{w_K(R\chi)}{w_K(R)}=\chi(N_{K[X]/K}H)^{-1}.
\]
Indeed the scalar coefficient \(c_\chi\) of this twist satisfies
\(v_{K[X]}(c_\chi/H)\ge m-2c_*\ge\max(a,2c_*+1)\).
In the single-coset formula the ordinary field value at
\(1+c_\chi/H\) cancels the extra additive trace, and \(\chi\)
kills its norm. The ratios determine \(N_{K[X]/K}H\) modulo
\(U_K^{c_*+1}\). For the trace, restrict the centre to \(U_K^{c_*+1}\), on which scalar matrices have grade \(2c_*+2\ge a\). Both data are unchanged by an unramified twist, and are Frobenius-equivariant by the trace additive character. Consequently equivalence to the conjugate even up to unramified twist would imply
\begin{equation*}
\fitmath{.987\linewidth}{v_K(p-p^\sigma)\ge a-c_*,\qquad
 v_K(c-c^\sigma)\ge c_*+2 .}
\end{equation*}
The minimum of \(2(a-c_*),\,2c_*+3\) is \(a+1\) for both parities of \(a\). Thus \(j\le a\) excludes such equivalence. This also shows that a change in ordinary presentation of the same rank-two representation changes the scaled companion by grade at least \(a+1\), after choosing the two companion bases. In particular the boundary digit at \(j=a\) is fixed. Conversely for \(j>a\) the substitution of a rational companion preserves the ordinary group and its character as above. With \(0<r<a\) the restriction on \(U_L^r\) changes under \(\sigma\) by the nontrivial ratio of the two last digits of \(\vartheta\). It is the same on every Teichm\"uller weight, including the missing-weight prescription, since \(U_L^1\subset U_D^1 N_{a,K}\). The ordinary quadratic type at a fixed rational companion distinguishes these restrictions by evaluating at the companion plus every scalar over \(K\), or by its intertwining. An unramified twist cannot remove the discrepancy. Thus both restrictions to inertia are inequivalent. The two induced constituents already have irreducible inertia by odd Swan, so induction gives precisely unramified stabilizer order two.

For the inverse at \(j\le a\), put \(h=\lfloor r/2\rfloor+1,\ t=\lceil r/2\rceil\). The needed inequalities are \(2h\ge a+1,\ j+t-1\ge a\). In the adjustment by \(y\) of order at least \(1-a\) the two coefficients of \(\varpi^a B y\) have respective weighted orders at least \(a+2\), by parity. The companion change consequently has grade at least \(a+1\). The simple character on \(U_{\mathfrak B}^hN_a\) is uniquely determined by the prescribed restriction on \(U_L^h\) and \(N_a\), since the quotient is additive and the order \(q^2-1\) averaging operator projects onto \(B^h\OO_L/B^a\OO_L\). In comparing two choices, first identify their groups modulo \(N_a\) by the bound \(j+t-1\ge a\). For the action of the uniformizer in the extended type the commutator lies in \(N_a\) and has phase one by the exact cyclic trace identity in the proof of Proposition~\ref{calcs:C3.22}. Principal units already act by scalars. For even \(r\) the fixed-point computation on the Heisenberg operator lines gives \(\sum m_\nu^2=\sum m_\nu=q\). Hence the \(q\) actual multiplicities are one and the character omitted from the \(q+1\) extensions is unique, including \(q=2\). Twist of the extension by a residue character moves that omission by exactly that character. This and the independent value on the uniformizer realize the prescribed ordinary \(K\)-type once. For \(r<a\) use the scalar action on the simple-character subgroup of the inducing representation \(\Lambda_{\rm rel}\) before inducing it to the larger compact group. The larger representation contains an orbit of such characters.

Conjugacy used in the reverse direction is the compact theorem for maximal simple types together with uniqueness of the extension inducing the given cuspidal, as recalled in \cite[p.~12]{BHLiftII}. The Teichm\"uller complement is conjugate under the pro-\(2\) kernel by applying Schur--Zassenhaus on finite quotients and compactness. The GJ comparison for both ranges uses the same two ideals. For \(h_\chi<a\) the determinant's nonlinear terms on \(N_a\) have base order at least \(a\), and the trace has order at least \(\lceil a/2\rceil>h_\chi/2\). For \(h_\chi\ge a\) use \(N_{h_\chi+1}\), giving the translated dual coset with \(N_{h_\chi}\). The additive factor on that last subgroup cancels pointwise against the ordinary representation action. Right multiplication by the unit \(1+H/C_\chi\) has modulus one, and the scalar reference cancels by the squared unramified rank-one induction formula. These checks still use the compact simple-type recursion, rank-two construction and local functional equations.
\end{proof}

\subsection{Completion of the unramified construction}\label{finish:thm:mixunr}

\begin{proof}[Proof of Theorem~\ref{thm:mixunr}]
Proposition~\ref{prop:unramified-candidate-bijection} gives the orbit
decomposition and the permutation signs.
In the compact descriptions used here the character is always that
of the specified extension. If written as an arithmetic inducing
line the unramified sign is included just once.

\proofstep{1}{Four constituents}\hypertarget{proofstep:2671035}{} Proposition~\ref{calcs:C2.25} gives exhaustion and the inverse.
Its three possibilities after removal of scalar digits correspond to
the finite comparison in \S\ref{app:A3}, the regular quartic comparison
in \S\ref{app:C1}, and the period-one comparison in \S\ref{app:C2}.
In the last case let \(r\) be the inner depth and \(h\) the depth of a
matching test after translation. Lemmas~\ref{calcs:C2.12}
and~\ref{calcs:C2.13} treat \(h\le r\) and \(r<h<m\), respectively,
with the separate finite calculation at \(h=r=0\).
In particular, the ordinary torus bound in Lemma~\ref{calcs:C2.13}
also covers \(r=0<h\). The remaining tests and the return from
translated data are included in Proposition~\ref{calcs:C2.24}.

\proofstep{2}{Two constituents}\hypertarget{proofstep:2673725}{}
At integral minimum the period-two inverse is the last case of
Proposition~\ref{calcs:C2.25}. At half-integral minimum
Proposition~\ref{calcs:C3.42} recovers the inducing orbit from the
extended type, including the prime-element value. Its separation at
\(r=a\) places equality in the range where the quartic field is
retained. The unramified lifts of the ordinary quadratic labels are
those of Proposition~\ref{prop:tamelabel}. Hence the inverses and the
signed comparisons refer to the same orbit in both cases.
\end{proof}

\chapter{Odd Swan conductor and ordinary characters}\label{ch:odd-start}

We turn to parameters with trivial unramified stabilizer and odd
minimum Swan conductor $s$. Our aim in Chapters~\ref{ch:odd-start}--\ref{ch:critical}
is Theorem~\ref{thm:modd}. Changing the coefficient of an ordinary
character can change the field generated by it. We must therefore
compare characters attached to different presentations of the same
type. The scalar integrals give the first constraint on this change.
The quadratic tests will determine the remaining choices.

\section{Restriction, scalar integrals and the three arithmetic cases}\runningguide{Part \thepart\quad\S\thesection\qquad Restriction, scalar integrals and the three arithmetic cases}
\label{sec:modd}

\subsection{Restriction and the phase of an odd power}

We first establish a descent lemma for tame towers of odd degree.
We shall use it in the odd-conductor construction and again at the
two smallest even minima in \S\ref{sec:medge}.

\begin{lemma}\label{lem:one-tower}
Let the source have rank $d=2$ or $4$, with irreducible wild
restriction on the Weil side and trivial unramified stabilizer
on the compact side. Test by an irreducible of smaller rank one
or two. Normalize the determinants and centres at $T$ to be one.
Suppose a tame Galois tower $K'/F$ of cyclic odd steps has degree
$M$ prime to $q^2-1$. Suppose the compact calculation upstairs
gives the $M$-th power of the ground central factor and that
the two comparisons of conductors and of determinants hold.
Then the signed comparison upstairs implies the signed comparison
over $F$.
\end{lemma}
\begin{proof}
A wild invariant in the tensor would give a nonzero map from
the dual of the irreducible wild source into a space of smaller
dimension. Tame restriction leaves the wild group unchanged.
Thus the smallest break of the tensor is strictly positive. At a cyclic step of degree $m$,
the regular representation minus $m$ trivial lines is tame of
dimension zero and determinant one. Its induction constant is one
by inverse pairing (the odd-order characters are trivial at $-1$).
Its break zero is strictly below half the smallest tensor break.
The exact determinant evaluation in the proof of
Lemma~\ref{lem:loc-signed-descent} and induction with trace
characters therefore raise the arithmetic factor to its
$m$-th power, even for several positive slopes. The ratio $\zeta$ of the two
ground factors therefore satisfies $\zeta^M=1$.

Work over $L=\mathbf Q(\mu_{2^\infty},\mu_{q^2-1})$.
We show that each factor is fixed up to $\mu_4$ by
$\operatorname{Aut}(\C/L)$. On the Weil side normalization gives
finite image (a Frobenius power centralizing inertia is scalar
with torsion determinant). Wild characters are fixed. For an
irreducible wild restriction the intertwining line thus gives a
tame twist, of order dividing the rank by the fixed determinant.
It is unramified since $q-1$ is odd. For a quadratic test
reducible on wild inertia, two distinct wild lines cannot be
interchanged by tame inertia, whose finite quotients have odd
order. For a scalar wild action the projective inertia image
is cyclic, so inertia again splits into lines. These lines are
distinct, since scalar inertia would make the Weil representation
reducible. Frobenius interchanges them, giving induction from
the unramified quadratic field. Rank-one tests and these inducing
lines are fixed: their unit values lie in $L$ and the determinant with
its permutation sign fixes the uniformizer value. Tate sums and
induction in degree zero give equivariance, since the values of $\psi_F$
and $\sqrt q$ lie in $L$. Unramified variation gives the claim.

On the compact side, for $g\in D^\times J^1$ with $D/F$ totally
ramified of degree $d$, a central $T$-power puts $g^d$ in
$\OO_D^\times J^1$, whose $(q-1)$-st powers lie in the pro-two
group $J^1$. Thus the normalized type eigenvalues lie in $L$.
This also handles a totally ramified quadratic test.
For an unramified quadratic inducing line the residue values
have order dividing \(q^2-1\), the principal values have
two-power order and the normalized central value fixes the
uniformizer label, including the unramified sign. The type characters, compact inductions and hence the
functional equation with its measures and Whittaker character
are fixed. Now $\zeta^4\in L$ and $L\cap\mu_M=\{1\}$ by
coprimality of cyclotomic conductors. Since $M$ is odd, $\zeta=1$.
The conductor comparison undoes normalization.
\end{proof}

\noindent\emph{Descent after tame variation.}
We record a consequence of the proof for use when the degree
has a factor in common with \(q-1\). Suppose the source and
the test are irreducible on wild inertia on the Weil side
and arise from totally ramified types on the linear side,
allowing a character as test. Assume the ranks are four and
one or two, or two and one, and that each determinant matches
the corresponding central character. Let \(\Delta\) be the
quotient of the arithmetic and compact factors at the centre,
or the quotient for two such compact sources with the same
central character. Assume \(\Delta\) is
unchanged by tame and unramified twists of the test. If
\(\Delta^{n}\) is a root of unity of two-power order for
some odd \(n\), then \(\Delta\) has two-power order.

Indeed we may normalize the two central characters independently.
For a rank \(a\) equal to \(1,2\) or \(4\), the \(a\)-th power map
is bijective on residue characters. A tame twist removes the
residue part and an unramified twist makes the value at \(T\)
one. The remaining central character has finite two-power order.
For a quotient of two compact comparisons use the same twist on
both sources. Moving a source twist to the test preserves the
quotient by hypothesis.

Now take \(L_2=\mathbf Q(\mu_{2^\infty})\).
In the type of rank \(a\), write \(g=xh\) with \(x\in D^\times\)
and \(h\in J^1\). Since \(D/F\) is totally ramified,
\[
 g^a T^{-v_D(x)}\in\OO_D^\times J^1
                    =\mu_{q-1}(F)J^1 .
\]
The first factor acts centrally with two-power order and
\(J^1\) is pro-two. Thus all type eigenvalues lie in \(L_2\).
The argument with the functional equation above fixes the
compact factors over \(L_2\). For each Weil input, conjugation
over \(L_2\) preserves the wild character and determinant, so
the intertwining line gives an unramified twist of order
dividing \(a\). The tensor therefore changes by an unramified
twist of order dividing four, even when it is reducible.
Consequently \(\Delta^4\in L_2\). Since \(L_2\) contains
no nontrivial root of unity of odd order and \(\Delta\) has
finite order, the assertion follows.

\begin{lemma}[Odd tame Galois towers with large indices]\label{lem:odd-large-tower}
For a prime \(f>q^2+15\) and a prime divisor
\(r\mid 2^f-1\), both \(2\) and \(q\) have
order \(f\) modulo \(r\), and \(r>f\).
Consequently \(K'=F_f(T^{1/r})\) is Galois
of degree \(fr\). Such towers have arbitrarily
large odd residue and ramification degrees and
permit the simultaneous source and test lifts
with a fixed coefficient embedding.
\end{lemma}

\begin{proof}
Write \(q=2^b\). Since \(r\mid 2^f-1\), the order of \(2\)
modulo \(r\) divides the prime \(f\) and is not one. Also \(b<f\),
so \(q\) has the same order. Hence \(f\mid r-1\), and
\(F_f\) contains the \(r\)-th roots of unity. The polynomial
\(X^r-T\) is Eisenstein over \(F_f\) and splits over \(K'\).
Thus \(K'/F\) is Galois with cyclic steps of degrees \(f,r\).
Both primes exceed \(q^2-1\), as required in
Lemma~\ref{lem:one-tower}. Fix the coefficient embedding before
lifting source and tests to this tower. The degree conditions
alone give no compact power identity. That hypothesis of
Lemma~\ref{lem:one-tower} must be verified for the chosen lifts.
\end{proof}

\subsection{Two scalar integrals and a polynomial identity}
\label{sec:ordinary}

Let $s$ be odd and put $j=(s+1)/2$. At a minimum the quartic
type is given by a coefficient $\beta$ and a character $\Lambda$ on
$D^\times(1+\frP^j)$, where
\[
 D=F[\beta],\quad v_D\beta=-s,\qquad
 \Lambda(1+X)=\psi_F(\tr(\beta X))
                       \quad(X\in\frP^j).
\]
The degree and the level are coprime, so the stratum is minimal.
There is no alternating quotient at an odd level.

\begin{lemma}\label{lem:two-scalar-integrals}
Let $\pi$ be the corresponding compact induction. Write $h=\Sw(\chi)$
and take an ordinary coefficient $c$ for $\chi$ on
$U_F^{\lfloor h/2\rfloor+1}$, with $c=0$ if $h=0$.
Put $\chi_D=\chi\circ\Nm_{D/F}$ and $y=\beta+c$. Then
\begin{align}
 w(\pi\chi)&=\frac{\psi_F(\Tr_{D/F}y)}{(\Lambda\chi_D)(y)}
                 &&(4h<s),\label{eq:mscalar}\\
 \frac{w(\pi\chi)}{w(\chi)^4}
        &=\frac{\psi_F(\Tr_{D/F}\beta)}
                  {\Lambda(y)\chi_D(y/c)}
                 &&(4h>s).\label{eq:mscalarhigh}
\end{align}
\end{lemma}
\begin{proof}
Put $m=\max(s,4h)$, $b=\lfloor m/2\rfloor+1$ and
$d=m+1-b=\lceil m/2\rceil$. Thus $b\ge d\ge j$ and
$v_D(y)=-m$. For the self-dual trace measure,
$(\frP^b)^\perp=\frP^{1-b}$ and
$\vol(\frP^b)=q^{2-4b}$:
the entry bound $\lceil(b+k-i)/4\rceil$ in a chain basis
has transposed dual bound $1-\lceil(b+k-i)/4\rceil$,
and each successive index is $q^4$.

On $1+\frP^b$ take the test function
$\psi_F(-\tr(yX))$ at $1+X$. It cancels the twisted type
coefficient since $\tr X$ has depth at least $\lceil b/4\rceil
\ge\lfloor h/2\rfloor+1$ and higher determinant terms have
depth at least $\lceil2b/4\rceil>h$. Fourier transformation gives
support $y+\frP^{1-b}=y(1+\frP^d)$.
At $y(1+X)$ the $\beta$-phase again cancels, leaving
\[
 \frac{\psi_F(\Tr_{D/F}y)}{\Lambda(y)\chi_D(y)}
 \,\frac{\psi_F(c\tr X)}{\chi(\det(1+X))}.
\]
The common measure and determinant multiplier at the centre is
$q^{2-4b+2m}\vol(1+\frP^d)/
\vol(1+\frP^b)$ with the second fraction
in the display averaged over $1+\frP^d$.

If $m=s$, then $b=d=j$, so multiplier and average are one.
If $m=4h$, then $b=d+1$ and $d=2h$. Repeat with $cI$ and the
spherical coefficient of the normalized induction of four
trivial characters twisted by $\chi$. The multiplier and the
entire average coincide, including the middle grade for even $h$.
Their product is nonzero by the functional equation. Dividing
by this reference factor $w(\chi)^4$ cancels $\psi_F(4c)$
and replaces $\chi_D(y)$ by $\chi_D(y/c)$.

\end{proof}

\begin{proposition}[Polynomial reduction of higher quadratic tests]
For the preceding odd-Swan quartic type and a quadratic
test of integral depth \(h>s/4\), take the full coefficient
\(C\in H\) and field label \(\vartheta\) of the quadratic type.
For a scalar translate use \(C=C_0+c_\chi\) and
\(\vartheta=\vartheta_0(\chi\circ N_{H/F})\) from its minimal
presentation, retaining an integral residue generator at
a tame minimum. Put
\(g_C(W)=\Nm_{H/F}(W+C)\) and
\(f_\beta(W)=\Nm_{D/F}(W+\beta)\). Then
\begin{equation}\label{eq:short-high}
 \frac{w(\pi\times\tau)}{w(\tau)^4}
 =\frac{\psi_F(2\Tr_{D/F}\beta)}
 {\Lambda(g_C(\beta))\vartheta(f_\beta(C)/C^4)}.
\end{equation}
The polynomial block identity \eqref{eq:short-block}
also supplies the reduction in both orders of the
half-integral depths.
\end{proposition}

\begin{proof}
For a quadratic test use its ordinary coefficient $C\in H$,
full field label $\vartheta$ (including scalar translation)
and opposite Whittaker character. Put
$g_C(W)=\Nm_{H/F}(W+C)$, $f_\beta(W)=\Nm_{D/F}(W+\beta)$.
For $X=T^a\beta$, $Z=-T^a C$ divide the polynomial $\Phi$ of $X$
twice by that of $Z$:
\[
 g=W^2+pW+n,\qquad \Phi=g^2+(a_0+a_1W)g+b_0+b_1W .
\]
For $\delta\in F^\times$ put $R=g(X)/\delta$, $B=\Phi(Z)/\delta^2$.
Write $M$ for multiplication in $1,X,R,XR$ or $1,Z$, $G=M_Z$,
and $P(Y)=\left(\begin{smallmatrix}0&I\\Y&0\end{smallmatrix}\right)$.
Then

\begin{equation}\label{eq:short-block}
 U=P(-M_B^{-1})M_R=
 \begin{pmatrix}I&J/\delta\\0&I-a_1E_{12}\end{pmatrix},\qquad
 J=\begin{pmatrix}-a_0&a_1a_0+a_1n-b_1\\
                   -a_1&-a_0+a_1p+a_1^2\end{pmatrix}.
\end{equation}
Indeed $X^2=\delta R-pX-n$ and
$\delta^2R^2=-\delta(a_0+a_1X)R-b_0-b_1X$ give the last
two columns by multiplication by $1,X$. Thus $M_X$ has
subdiagonal $1,\delta,1$ and upper blocks $G,-\delta M_Be_1e_2^t$.
Since $M_R$ commutes with $M_X$, the last diagonal block of
$UM_XU^{-1}$ is $M_B^{-1}GM_B=G$. Hence the trace against
$U^{-1}\diag(0,Y)U$ is $\tr(GY)$.
The generic phase is $\psi_F(-2T^{-a}a_1)
=\psi_F(2\Tr_{D/F}\beta+4\Tr_{H/F}C)$ by the cubic coefficient,
and $\omega_\tau(-1)$ from $-M_B^{-1}$ cancels
$\omega_\tau(-1)^3$ in the functional equation.

The remaining integral calculation is given in
step~\hyperlink{proofstep:3197388}{(3)} of the proof of
Lemma~\ref{calcs:D1.1}. That calculation takes
\eqref{eq:short-block} as input and proves the equality
of the two projected integrands after removal of the field
values and the upper phases.
Dividing there by the integral for \(\Phi=W^4\), whose test
value uses \(C^4\), gives \eqref{eq:short-high}.
\end{proof}

\subsection{The correspondence at odd minimum Swan conductor}

\begin{theorem}[The odd minimum in mixed characteristic]\label{thm:modd}
Let the unramified stabilizer be trivial and the minimum $s$ be
odd. There is a bijection on this stratum, compatible with the
centres and with each signed factor against a character or a
supercuspidal quadratic test, including all scalar translates.
\end{theorem}

The proof occupies the rest of this chapter and
Chapters~\ref{ch:odd-high}--\ref{ch:critical}. We first derive
the scalar and quadratic identities for ordinary characters. The
relative breaks then separate the strict and equal increments from
the critical case. Proposition~\ref{calcs:D6.1} gives the descent
along the tame tower, including the independence of that tower.
In \S\ref{finish:thm:modd} we combine these comparisons with the
inverse on each of the three families.

\section{Ordinary characters and scalar phases}\label{app:D1}\runningguide{Part \thepart\quad\S\thesection\qquad Ordinary characters and scalar phases}

In Chapters~\ref{ch:odd-start}--\ref{ch:critical}, $s$ denotes the odd minimum, $e=v_F(2)$ and $D_0=s/4$. The coefficient of the compact type is varied inside the coset on which its ordinary character is unchanged. The scalar and two possible quadratic endpoints below are used with the same label. The unramified quadratic calculation is included with its valuation sign.

\subsection{Compact integrals and the common coefficient}

\begin{lemma}[Compact integrals at odd quartic Swan conductor]\label{calcs:D1.1}
For an odd-Swan quartic compact type, the standard and quadratic-test integrals are determined by the signed norm-polynomial endpoints of the compact coefficient. The formulas cover every strict source/test depth ordering, retain the full middle coefficients, and give quadratic-test Artin conductor \(8+8\max(s/4,t)\) for test depth \(t\).
\end{lemma}
\begin{proof}
We use only the compact representation and its tests. The
matrix calculation also applies to the characteristic-two
endpoints in \eqref{rev-unr-polynomial} and
\S\ref{rev-odd-endpoints}. Here the conjugate with lower-right
block \(G\) is \(UM_XU^{-1}\). Cyclicity preserves the trace
pairing, but in mixed characteristic we must keep both signs.

Take conductor ideal \(\pp_F\), \(\psi_a(x)=\psi_F(\varpi^{-a}x)\), and write \(z\) for the analytic parameter. The quartic has ordinary coefficient \(\beta\) in \(D\), \(v_D\beta=-s\) odd, full label \(\Lambda\), matrix group \(1+\frP^j,\ j=(s+1)/2\). Normalize the seed to one. For a nonzero vector or covector the stabilizer in \(D^\times(1+\frP^j)\) lies in \(1+\frP^j\). For vectors this follows by comparing \(e^{-1}-1\) with the matrix increment on that vector. For a covector \(l\) and \(v_D(e^{-1}-1)=b<j\), the equality \(l(M_{e^{-1}}-1)=lY,\ Y\in\frP^j\), would force \(l(\pp_D^{i+b})=l(\pp_D^{i+j})\) for all \(i\), impossible by iteration. Thus the seed on \(N_4D^\times(1+\frP^j)\) with generic and type characters is well defined in the Hessenberg bases below, and has the asserted mirabolic restriction.

The two scalar integrals are those of
Lemma~\ref{lem:two-scalar-integrals}. We now evaluate the quadratic integral
on the same ordinary subgroup, retaining both possible orders of the depths.

We use the notation and identity \eqref{eq:short-block} with
$T=\varpi$ in the chart of \eqref{eq:normala}. Thus $U=P(-M_B^{-1})M_R$,
with $R=\varpi^{2a}g_C(\beta)/\delta$ and
$B=\varpi^{4a}f_\beta(C)/\delta^2$. For unramified quadratic
induction from $\eta$ use $\vartheta=(-1)^{v_H}\eta$.

We give the support and projection details to distinguish the use of this identity from an assertion about automorphic base change. The direct and dual arguments are \(\diag(y,I)\) and \(P(y)n_+(c e_2^t)\) as in \eqref{eq:normala}, where \(c\) is now an integration column. A lower block \(L\) with just its first row nonzero imposes the Fourier cut against that row: conjugating by the dual argument gives top-left \(I-Lc e_2^t\), top-right \(Ly^{-1}\), and no other generic contribution. The right trace is zero since \(e_2^tL=0\). After cutting the column to a subgroup with trivial action, use \(c=0\). In the weighted chart with \(\delta=\varpi\) the passage back to the ordinary adjacent weights multiplies the quotient by \(\omega_\Pi(\varpi)^{-1}\omega_\tau(\varpi)^{-2}q^{-4(1/2-z)}\). This follows by conjugation with \(\diag(I,\varpi I)\), sending \(y\) to \(\varpi^2 y\), the column to \(\varpi^{-1}c\), with an overall central scalar \(\varpi^{-1}\). Returning from \(\psi_a\) to \(\psi_F\) contributes \(\omega_\Pi(\varpi)^{2a}\omega_\tau(\varpi)^{4a}q^{8a(1/2-z)}\). The central powers cancel those in \(R=\varpi^{2a}g_C(\beta)/\delta\) and \(B=\varpi^{4a}f_\beta(C)/\delta^2\).

\proofstep{1}{Test of smaller depth}\hypertarget{proofstep:3192731}{}  First take either a minimal ramified test of Swan \(2t-1\) with \(2(2t-1)<s\), or one from an unramified field of integral height \(h<s/4\) with nonscalar leading term or tame. Put \(a=\lceil s/4\rceil,\ d=4a-s=1\) or \(3,\ \delta=1\), and \(D_1=a-t\) or \(a-h\), respectively. For a tame test use an integral generator for its scalar coefficient. The weights of the grouped basis are \(0,d,2d,3d\), since \(v_F Z>d/4\). Division gives lower bounds \(1,\lceil d/2\rceil,d,d\) for the valuations of \(a_1,a_0,b_1,b_0\), with the last exact. Hence \(U\) preserves the chain: the entries in positions \(13,24,23,14,34\) have depths at least \(\lceil d/2\rceil,\lceil d/2\rceil,1,d,1\).

The direct support modulo \(N_2\) is the top block \(1+Y\) of the ordinary matrix subgroup by the covector argument. Its diagonal, upper and lower exponents are \(l=\lceil a/2\rceil,\ b=\lfloor a/2\rfloor+1,\ f=\lceil(j-d)/4\rceil\). The test vector in the scaled basis removes its left upper entry first. The remaining lower entry has depth \(f+D_1\), at least \(\lfloor h/2\rfloor+1\) or \(\lfloor t/2\rfloor\), respectively for unramified or ramified fields. The diagonal increments have depth \(l\), at least
\(\lfloor h/2\rfloor+1\) or \(\lceil t/2\rceil\) respectively.
In the upper entry the denominator error is invisible by
\(b+l=a+1\), and the change to the first diagonal entry
has zero trace pairing since \(G_{11}=0\). The test therefore contributes \(\psi_a(-\tr(GY))\), cancelling the source. For the dual column the permitted first row has depths \(b_1'=\lceil(j-2d)/4\rceil,\ b_2'=\lceil(j-d)/4\rceil\), so the cut is to depths \(a+1-b_i'\). These are precisely the ordinary thresholds for entries \(14,24\), with trivial action. Its self-dual volume is \(q^{b_1'+b_2'-a-1}=q^{-d}\). At zero column \(P(y)M_R\) fixes the first vector. By the vector stabilizer argument its bottom-right block gives the same support with \(y=(1+Y)(-M_B^{-1})\) modulo \(N_2\), since the last block of \(U\) normalizes the subgroup. Conversely the trace identity gives exactly the direct cancellation there. For the unramified field \(B/b_0\in U_H^{D_1}\), so only central and principal field values are used. For the ramified type the whole field acts by its character. Finally \(|\det y|=q^{2d}\). The quotient is therefore
\begin{equation*}
\fitmath{.987\linewidth}{\frac{\psi_F(2\Tr_D\beta+4\Tr_H C)}
 {\Lambda(g_C(\beta))\vartheta(f_\beta(C))}\ q^{2s(1/2-z)} .}
\end{equation*}
These formulas use the finite Heisenberg eigenline in the even unramified case. On the middle digit the upper unipotent line is disjoint from the quadratic field centralizer and is Lagrangian modulo it, so the generic weight occurs; the principal field units already act by the given simple character.

\proofstep{2}{Minimal ramified test of greater depth}\hypertarget{proofstep:3195404}{} Now take a twist-minimal ramified test of greater depth.  Here \(a=t,\ \delta=\varpi,\ d'=4t-s>2\). In \(1,X,X^2/\varpi,X^3/\varpi\) use the auxiliary period-two chain of weights \(w_i=0,1,0,1\) for \(i=0,1,2,3\). Physical weights are \(2w_i+i(d'-2)\). Multiplication by \(X\) gains at least one auxiliary grade, including on the last column by \(v_F([W^{4-i}]\Phi)\ge\lceil i d'/4\rceil\). The grouped basis change is upper and preserves this chain since \(p,n\in\pp_F\). So do \(U,M_R\) as automorphisms since \(a_1\in\pp_F,\ a_0,b_1\in\pp_F^2\) and \(B\) is a field unit. On \(1+\frP_{\rm aux}^t\) project to the trace character of \(M_X\) for \(\psi_t\). The raw seed has that value on this subgroup. Indeed in the scaled powers factor into upper unipotent and lower triangular parts. For \(i\ge k\) the latter has physical depth at least
\(4\lceil(t+w_k-w_i)/2\rceil+2(w_i-w_k)+(i-k)(d'-2)\ge2t\ge j\).
The product error has auxiliary grade \(2t+1\) after multiplication by \(X\), hence invisible. This reasoning also works at \(t=1\).

Write \(l=\lceil t/2\rceil,\ f=\lfloor t/2\rfloor\). The right upper blocks impose \(e_2^t(y-I)\in(\pp^f,\pp^l)\); the lower blocks cut the dual column to \((\pp^{f+1},\pp^l)\) of volume one, then impose \(y^{-1}e_1+M_Be_1\in(\pp^l,\pp^f)^t\). On the test support \(N_2 H^\times(1+\frP_H^t)\) these congruences give precisely the same period-two subgroup \(1+\frP_H^t\) directly and its translate by \(-M_B^{-1}\) dually. Here \(\frP_H\) denotes the matrix radical, and the assertion follows by writing the field element \(a'+b'Z\) with final row \((b',a'-pb')\) and first column \((a',b')^t\). The projected character retains the \(M_R\)-eigenvalue since \(M_R\) normalizes its group and commutes with \(M_X\). The block trace identity and the two transports therefore give the same displayed quotient with spectral exponent \(4(2t-1)(1/2-z)\).

\proofstep{3}{Test of greater integral depth \(h>s/4\)}\hypertarget{proofstep:3197388}{} Suppose the test has integral depth \(h>s/4\).  This includes the case where a dominant scalar twist of either kind of quadratic test gives the integral depth. We prove \eqref{eq:short-high} with $w$ replaced by
$\epsilon(z,\cdot,\psi_F)$ throughout.

Here \(C=C_0+c_\chi\) if the test is obtained from a minimal type at \(C_0\) by a scalar character with coefficient \(c_\chi\), and \(\vartheta\) includes its norm pullback. At tame minimum take \(C_0\) integral of quadratic residue. The proof compares two compact integrals, keeping the middle digit at even \(h\).

Put \(a=h,\delta=1,\ \ell=\lceil h/2\rceil,\ b=\lfloor h/2\rfloor+1\). Write \(K_i^{(r)}=1+\pp_F^i M_r(\OO_F)\), and \(H_r=(N_r\cap K_\ell^{(r)})K_b^{(r)}\). The character with trace coefficient a Hessenberg integral matrix and character \(\psi_h\) is multiplicative there, since upper products have zero pairing and \(b+\ell=h+1\). On the test use its inverse with \(G\). We need the quadratic seed projected onto this character to have value one and to retain the prescribed field value on \(1+\varpi\OO_F[Z]\), including for a nonmaximal order.

In fact write \(Z=x+\varpi^d Z_0\), \(Z_0=-\varpi^{h_0} C_0\), \(d=h-h_0\ge0\), with \(h_0\) the minimal integer scaling exponent (half the odd Swan rounded up in the ramified case), \(x=-\varpi^h c_\chi\) or zero. Start with the true type seed in \(1,Z_0\), and use the triangular basis change \(B_0=\left(\begin{smallmatrix}1&x\\0&\varpi^d\end{smallmatrix}\right)\) and determinant twist. For \(s'\in\pp^b\), conjugating \(1+s'E_{21}\) by \(B_0\) gives the successive factors
\begin{equation*}
\fitmath{.987\linewidth}{n\left(\frac{-x^2s'\varpi^{-d}}{1-xs'}\right),\quad
 \diag((1-xs')^{-1},1-xs'),\quad
 1+\frac{\varpi^d s'}{1-xs'}E_{21}.}
\end{equation*}
The left factor uses generic equivariance; the others are ordinary in the initial type or in the tame congruence group. Replacing the denominator in the linear phase by one incurs order \(2b-h>0\). For the diagonal and upper factors the same triangular multiplication gives the trace character, since the scalar twist contributes \(-x\tr(k-I)\) under \(\psi_h\). Equivalently \(G=B_0^{-1}(xI+\varpi^d M_{Z_0})B_0\). Hence the raw seed has the required value throughout \(K_b^{(2)}\), and then throughout \(H_2\) by left equivariance. Probability projection retains value one. A principal field multiplier in \(1+\varpi\OO_F[Z]\) acts on the raw seed by the actual principal label. It preserves the projecting group by commutators of depth \(\ell+1\ge b\), and the character by commutation with \(G\). This gives the required projected eigenvalue.

For the source use the two operators \(X=\varpi^h\beta\) and \(X_*=J_4\), the shift of the monomial basis in \(F[W]/(W^4)\). The latter is a coordinate device for the reference representation induced from four trivial characters. Its generic seed for \(\psi_F\) may be chosen fixed by \(K_1^{(4)}\) and of value one, by the section on \(B_{\rm up}w_4 K_1^{(4)}\): the Jacquet integral at one integrates the trivial character on \(N_4\cap K_1^{(4)}\). Transport by \(\diag(1,\varpi^h,\varpi^{2h},\varpi^{3h})\) before grouping. In the actual power basis the physical weights are \(i(4h-s)\). The two companion matrices agree modulo \(\varpi\), and grouping in both uses the same upper unitriangular change \(P'\) to \(1,X,g(X),Xg(X)\). Denote the grouped matrices by \(A_i\) and the matrices of multiplication by \(g\) by \(R_i\), with \(i\) actual or reference. Both \(B_i=\Phi_i(Z)\) are units of \(\OO_F[Z]\), and \(B_* B_X^{-1}\in1+\varpi\OO_F[Z]\) since \(\Phi_X\equiv W^4\bmod\varpi\). Thus \(R_i,U_i\) are integral automorphisms, congruent with the corresponding reference matrices modulo \(\varpi\).

For \(k\in K_\ell^{(4)}\) factor \(P' k(P')^{-1}=u l\) into upper unipotent and lower triangular matrices of that depth. A lower entry in the actual powers has physical grade \(\ge4\ell\ge j\). In the reference its conjugate belongs to \(K_1^{(4)}\) and the lower trace vanishes. Hence the raw values in either case are
\begin{equation*}
\fitmath{.987\linewidth}{\psi_h\big(\tr(A_i(k-I))-
              \tr(M_{X_i}^{\rm powers}(u-I)(l-I))\big).}
\end{equation*}
The second term vanishes for \(k\in K_b^{(4)}\), and in general depends only on the common reduction of the operator and the leading digit of \(k-I\) at \(\ell\). Project each source on \(H_4\) by its trace character. This again preserves value one.

For clarity about support, let \(v=y^{-1}e_1,\ D_y=\det y,\ v^\perp=(-v_2,v_1)\). Then \(e_2^t y=D_y v^\perp\). The direct right upper blocks of the source impose \(e_2^t y\equiv e_2^t\bmod\pp^b\). Write \(w=D_yv\). Conjugation takes the left test root
\(n(D_y x)\) to \(1+xww^\perp\) on the right. For
\(x\in\pp^b\) the two characters require
\(D_y\equiv w^\perp Gw\equiv1\bmod\pp^\ell\), since
\(w\equiv e_1\bmod\pp^b\) and \(Ge_1=e_2\).
For \(x\in\pp^\ell\) the right element differs from \(n(x)\)
only in depth \(\ell+b=h+1\), hence belongs to \(H_2\) with
the same character. This gives \(D_y\equiv1\bmod\pp^b\).
Together with the last-row congruence it puts \(y\) in
\(N_2K_b^{(2)}\). Thus the direct integral is the same positive quotient volume in both models. Dually the lower blocks at depth \(b\) cut the column to \(\pp^\ell\oplus\pp^\ell\), of volume \(q^{h+1-2\ell}\), where the right action is trivial. They then force \(v\equiv-M_{B_i} e_1\bmod\pp^\ell\). Comparing the test characters for \(tD_y\in\pp^b\) gives \(D_y^{-1}\equiv v^\perp Gv\equiv\det M_{B_i}\bmod\pp^\ell\). Thus \(y(-M_{B_i})\) has inverse first column congruent
to \(e_1\) and determinant congruent to one modulo \(\pp^\ell\).
In both cuts the last-row and determinant conditions suffice
for the asserted coset. Subtract a multiple of the last row to
clear the upper right entry, using that the last entry is a unit.
This gives the necessary dual domain
\(y=k(-M_{B_i}^{-1})\) modulo \(N_2\), \(k\in K_\ell^{(2)}\). No assumption on the support of a scalar-twisted test is involved.

The dual domains have identical measures and determinant absolute values. For \(t\in H_4\) in the source projection put
\(p_i=U_i^{-1}\diag(I,k)U_i,\qquad y_i=R_i^{-1}t R_i .\)
Then \(P(k(-M_{B_i}^{-1}))t=U_i p_i y_i R_i^{-1}\). The reference right multiplier is trivial on the raw seed, being, before inversion, \(nI+p\varpi^h J_4+\varpi^{2h}J_4^2\) in its original coordinates. The actual multiplier contributes \(\Lambda(g(X))^{-1}\). In the raw traces the linear \(p_i\)-term is \(\tr(G(k-I))\); the \(y_i\)-term cancels the projecting character. The product terms agree modulo \(\pp^{2\ell+1}\), since \(p_i,y_i\) separately agree with their reference matrices modulo \(\pp^{\ell+1}\). The lower-triangular factorization terms agree for the same reason. The test ratio is precisely \(\vartheta(B_* B_X^{-1})\). The two upper generic values have quotient \(\psi_F(2\Tr_D\beta)\). By multiplicativity the reference factor is \(\epsilon(z,\tau,\psi_h)^4\). Transport to \(\psi_F\) cancels the scalar in \(g(X)\) and gives \eqref{eq:short-high}. This computation proves the signed compact ratio with exponent \(8h\) in the conductor-one convention.

\proofstep{4}{Unramified quadratic tests and scalar translates}\hypertarget{proofstep:3204449}{}  For \(H/F\) unramified, the two regimes just computed coincide with the scalar evaluations over \(H\) for the odd quartic with label \((-1)^{v_{DH}}\Lambda\circ N_{DH/D}\). In the smaller-depth formula \(v_H f_\beta(C)=-s\) is odd, giving the required sign. In \eqref{eq:short-high} the test unit has sign one and \(v_{DH}(\beta+C)=-4h\) is even. The fourth power of its standard reference agrees by the ordinary rank-two correspondence and \(\lambda_{H/F}^4=1\). If a lower unramified test has scalar leading term, move that scalar to the source; \(\beta\) changes to \(\beta+c_\chi\), still of odd grade, and its label acquires the norm twist on both fields by transitivity. The same transfer treats a scalar twist of a ramified minimum when the scalar dominates that minimum but stays below \(s/4\). If the ramified minimum dominates the scalar, absorb the twist in its ordinary type by the determinant expansion. This exhausts the strict depth orders. The arguments use the elementary type data, JPSS, Godement--Jacquet and multiplicativity, independently of any rank-four LLC or arithmetic construction over another local field.
\end{proof}

\begin{lemma}[Reduction of high quadratic tests to scalar tests]\label{calcs:D1.2}
Let an odd-Swan quartic compact--Weil pair have the same determinant and depth \(d\), and suppose its scalar local factors agree at every height greater than \(3d/2\). Then its local factors agree for every quadratic test of depth greater than \(3d/2\).
\end{lemma}
\begin{proof}
\proofstep{1}{Reduction of high quadratic tests to scalar identities}\hypertarget{proofstep:3206005}{}  Write \(s=4d\) and let \(\omega\) denote
the common central character of \(\Pi\) and determinant of \(Y\).
We use the scalar identities for \(h>3d/2\) independently of the
quadratic comparison.

We first compute a standard twist quotient using only rank one
and the period-two standard integral. Lemma~\ref{calcs:D1.4}
will use this computation independently of the comparison to
be deduced here. Set \(S=\Tr_D\beta,\ E=e_2(\beta)\). In the scalar case use \(C=c_\chi,\ \vartheta=\chi,\ u=1/C,\ v=0,\ t=h\). In the quadratic case take \(C,\vartheta\) from \eqref{eq:short-high} or the ramified minimal integral and \(u=\Tr(1/C),\ v=N(C)^{-1}\). Let \(\sigma\) be the test of rank \(a=1,2\). In rank one take the norm and trace to be the identity. We claim that
\[
 \frac{w(\sigma\omega)}{w(\sigma)}
 =\frac{\psi_F(aS)}
 {\vartheta(1+S/C)\,\omega(N(C+S))}.
\]
Indeed $S$ is ordinary for $\omega$ on units of grade $>d/2$.
For this quotient alone the strict inequality $t>d$ suffices.
More generally the same proof works for a character $\omega$
of height at most $d$ with ordinary coefficient $S$ of order
at least $-d$ on the indicated grades.
For a line, translate the Tate centre from $C$ to $C+S$.
The sum on $U^{\lceil t/2\rceil}$ remaining after the Fourier cut
is unchanged, since the new linear term there cancels $\omega$.
This includes the middle digit at even height. The same argument
over an unramified inducing field works because the norm's quadratic
term has depth $\ge 2\lceil t/2\rceil>d$ there, and the induction
sign cancels.

For a ramified minimal type let $C_0,\vartheta_0$ be its coefficient
and label, $s_0=-v_H(C_0)$ odd. The proof of
Lemma~\ref{lem:two-scalar-integrals} in period two uses
$m=\max(s_0,2\Sw\eta)$ for a scalar twist $\eta$. In fact
the transposed dual bound is unchanged, each radical quotient has
size $q^2$, and the volume of the $b$-th lattice is $q^{1-2b}$.
At odd $m$ the two cutoffs coincide and the normalized multiplier
is $q^{1-2b+m}=1$. Thus if $t=s_0/2$, the standard values
at $C$ and $C+S$ are $\psi_F(\Tr_H C)/\vartheta(C)$ and
$\psi_F(\Tr_H(C+S))/(\vartheta\omega_H)(C+S)$,
where $\omega_H=\omega\circ N$. The lower scalar twist, if present,
is included in $\vartheta$.
If $t=\Sw\eta>s_0/2$, write $C=C_0+c_\eta$ and
$\vartheta=\vartheta_0\eta_H$. Now the cutoffs are $t+1,t$.
The residual average on the $t$-th matrix subgroup coincides with
the one for two trivial inducing lines twisted by $\eta$, since
the $C_0$-term cancels there. This gives
\[
 \frac{w(\sigma)}{w(\eta)^2}
 =\frac{\psi_F(\Tr_H C_0)}
 {\vartheta_0(C)\,\eta_H(C/c_\eta)}.
\]
Apply the same formula to $\eta\omega$ with coefficient $c_\eta+S$,
then divide and use the rank-one quotient twice. The factors at
$c_\eta$ and $c_\eta+S$ cancel, proving the claim.

For the compact pair formula use
\(g_C(\beta)=N(C)(1+u\beta+v\beta^2)\) in rank two and
\(C+\beta=C(1+u\beta)\) in rank one. In either case the
central value \(\omega(N(C))\) cancels against the one in
the standard quotient. Dividing gives
\begin{equation*}
\fitmath{.987\linewidth}{\frac{w(\Pi\times\sigma)}{w(\sigma)^3w(\sigma\omega)}
 =\frac{\omega(1+uS+vS^2)}
 {\Lambda(1+u\beta+v\beta^2)\,
 \vartheta\big((1+S/C+E/C^2+e_3/C^3+e_4/C^4)/(1+S/C)\big)}
 =\psi_F(Eu).}
\end{equation*}
Indeed the first two arguments differ from one by terms of order at least \(t-d>d/2\). They give phases \(uS^2,\ u\Tr_D(\beta^2)\), since \(2t-3d>0\). The last increment has order \(\ge2(t-d)>t/2\) in ground units, so is ordinary even with the scalar twist, and its phase is \(Eu\) by the same error bound. Now \(S^2-\Tr_D(\beta^2)=2E\). The identical scalar calculation in rank two gives the compact coefficient \(\det C\) of the arithmetic argument (omit terms past degree two and use one copy of \(w(\chi)\) in the relative denominator).

On the Weil side apply Lemma~\ref{calcs:D1.4} to
\(W(Y)=Y-3-\det Y\). The same quotient has value
\(\psi_F(A_Yu)\), since the standard factors of \(\sigma\)
and \(\sigma\omega\) are already matched in ranks one and two.
Put \(H=\lfloor3d/2\rfloor+1\). Every \(c\) of valuation
\(-H\) occurs as a scalar coefficient. Indeed
\(1+x\mapsto\psi_F(cx)\) on \(U_F^{\lfloor H/2\rfloor+1}\)
extends to \(F^\times\) and has height \(H\).
The scalar hypothesis therefore gives
\(\psi_F((A_Y-E)/c)=1\) on this shell. As the reciprocals
generate \(\pp_F^H\) additively, even when \(q=2\), one has
\(v_F(A_Y-E)\ge 1-H\). For every quadratic test in the
statement \(v_F u\ge t>3d/2\), hence \(v_Fu\ge H\).
The phases agree. The strict depth inequality gives a single
tensor break \(t\), and Lemma~\ref{calcs:D1.1} gives the same
exponent. The Euler factors are trivial.

The boundary $3d/2=3s/8$ cannot be a rank-one or rank-two
test depth since $s$ is odd.
\end{proof}

\begin{lemma}[The common coefficient of high scalar and quadratic factors]\label{calcs:D1.4}
Let \(Y\) be an irreducible quartic Weil representation over a dyadic field \(F\), with upper break \(d>0\), and put \(W(Y)=Y-3-\det Y\). For a quadratic parameter \(T\) of break \(t>3d/2\), with signed compact coefficient \(\beta_\tau\),
\[
 w_F(W(Y)\otimes T)=\psi_F\bigl(A_Y\tr(\beta_\tau^{-1})\bigr),
\]
where \(A_Y\) is the coefficient governing the high scalar comparisons. For an odd quartic compact type of Swan \(s\), coefficient \(\beta\), and proposed parameter \(Y\) of the correct depth and determinant, the congruence \(A_Y\equiv e_2(\beta)\pmod{\pp_F^{-\lfloor3s/8\rfloor}}\) therefore gives all scalar and quadratic tests above depth \(3s/8\).
\end{lemma}
\begin{proof}
We use the signed compact matrix coefficient \(\beta_\tau\) from the preceding quadratic integral for the genuine local rank-two representation. We construct the scalar coefficient before using any high
quadratic comparison. We need it only for representations of
rank at most four.

\emph{Scalar induction.}
For a representation \(Z\) of rank \(r\) write \(W(Z)=Z-(r-1)-\det Z\).
The scalar assertion to be established is
\[
 w(W(Z)\chi)=\psi(A_Z/c_\chi)
       \qquad (H=\Sw\chi>3D/2),
\]
where \(D\) bounds the breaks of \(Z\) and \(c_\chi\) is any
ordinary coefficient on \(U^{\lfloor H/2\rfloor+1}\).
Changing it by order \(\ge-H/2\) changes the argument by
order at least \(3H/2-2D>0\).
Normalize an additive character on each ground field to conductor ideal \(\pp\). Let \(L_Z\) linearize its determinant on \(U^{>D/2}\).
We construct the coefficients with \(v(L_Z)\ge-D,\ v(A_Z)\ge-2D\).
First work over a finite 2-group. Put \(A_\lambda=0\) for a line. For a sum use
\[
 W(X\oplus Z)=W(X)+W(Z)+W(\det X\oplus\det Z),\qquad
 A_{X\oplus Z}=A_X+A_Z+L_X L_Z .
\]
Indeed for two lines with linearizers \(b,b'\) the Tate quotients
below give the phase \(bb'/c_\chi\). The line actions contribute
\(2bb'/c_\chi\) and the high character contributes
\(-bb'/c_\chi\). The discarded orders are at least \(2H-3D>0\).
 For \(Z=\Ind_{P/B}V\), \(r=\dim V\in\{1,2\}\), let \(i\) be the quadratic break (zero for an unramified extension). Write \(\psi_P=\psi_B\Tr_{P/B}(a_P\cdot)\), \(v_P(a_P)=-i\), taking \(a_P=1\) in the unramified case. Let \(k\) be an ordinary coefficient of the quadratic character \(\kappa_{P/B}\), zero in the unramified case. With \(\ell=a_PL_V,\ C=a_P^2A_V\), choose
\begin{equation*}
\fitmath{.987\linewidth}{A_Z=\Tr C+N\ell+r k\Tr\ell+\binom r2 k^2 .}
\end{equation*}
A unit change of additive normalization rescales \(L\) and \(A\) with degrees \(-1,-2\); thus the raw expressions here use one trace character throughout. For an irreducible of degree two or four, take a monomial
realization of the finite \(2\)-group and an index-two subgroup
containing a line stabilizer. Transitivity of induction gives
the stated form. The groups of upper number \(>D\) act
trivially on the two cosets, hence \(i\le D\). In the ramified
case upper numbering gives the bound \(2D-i\) on the breaks
of \(V\), and in the unramified case the bound is \(D\).
Thus the raw quantities \(\ell,C\) have ground valuations
at least \(-D,-2D\). The displayed rule preserves the required
bounds. Reducible restrictions use the sum rule.

For the sign in the induction formula first take a line \(\lambda\) on \(P\) and write \(l=\Tr\ell,\ n=N\ell\). For \(\chi\) of Swan \(H>3D/2\) put \(c=c_\chi\). The Tate quotient over \(P\) for \(\lambda\chi_P\) against \(\chi_P\) is \(\lambda(c+\ell)^{-1}\chi(N(1+\ell/c))^{-1}\psi_B(l)\). In the ramified case use \(U_P^{H+1}\) in both integrals. There \(\chi_P\) has raw coefficient \(c\) by the norm identity; Fourier duality leaves units of level \(H-i\), which exceed half the break of \(\lambda\), since \(H>D+i/2\). Thus their residual sums agree after taking out the endpoints. In the unramified case the same check uses the usual half-depth partition. Over \(B\) the identical formula holds for a character \(\eta\) with linearizer \(b\), with \(\ell\) replaced by \(b\). Induction gives the relative factor as this quotient over \(P\) times \(w_B(\kappa\chi)/w_B(\kappa\lambda|_{B^\times}\chi)\). The low characters act at
\((c+k+l)/(c+\ell)\) for \(\lambda\) and
\((c+k+l)/(c+k)\) for \(\kappa\). The first increment
has \(P\)-order at least \(2(H-D)>(2D-i)/2\) in the ramified
case, and the ground increment has order at least \(H-D>D/2\).
The numerator of the resulting phase over \(c\) is
\[
 l(k+l)-\Tr(\ell^2)+kl=2(n+kl).
\] The \(\chi\) argument is \((1+(k+l)/c)/((1+k/c)(1+l/c+n/c^2))\); its phase is \(\psi_B(-(n+kl)/c)\). Errors have valuation at least \(2H-3D>0\). The standalone additive endpoints cancel. This proves the positive \(n+kl\). For \(r=2\), expand \(W(\Ind V)=\Ind W(V)+W(\Ind\det V)+W(\kappa\oplus\kappa(\det V)|_{B^\times})\). For the first summand use the scalar law over \(P\), which applies since \(2H-i>3(2D-i)/2\) in the ramified case. On \(v_P(x)>(2H-i)/2\) the trace lies above \(H/2\), and the extra factor \(\psi_B(cNx)\) is additive there (the cross trace has valuation \(>H\)). It vanishes on \(\pp_P^{H+1}\). Duality gives the raw linearizer \(c+a\) with \(v_P a\ge-H-i\). Replacing \(C/(c+a)\) by \(C/c\) incurs error of valuation \(\ge3H-4D-i>-i\), where \(v_PC\ge-4D\). Thus the contribution is \(\Tr C\). In the unramified case the pullback has coefficient \(c\) exactly. The other two give the remaining terms of the displayed coefficient.

\emph{Restriction with the trace additive character.}
We keep the induction presentation when restricting, decomposing
the two cosets if the inducing extension splits. The scalar
calculation for \(\Ind V\) above only uses the rank and the
profile of \(V\), so it still applies to a reducible restriction.
The necessary quadratic restriction estimate is as follows. For ramified \(M/B\) of break \(j\le D\), one can use the preceding choices so that
\begin{equation*}
\fitmath{.987\linewidth}{v_M(a_M L_{Z_M}-L_Z)\ge-D-j,\qquad
 v_M(a_M^2 A_{Z_M}-A_Z)\ge-3D-j .}
\end{equation*}
For unramified \(M/B\) there are choices giving equality of the coefficients themselves. For the first inequality compare determinant characters on \(U_M^{\lfloor D\rfloor+1}\): the nonlinear norm term has \(B\)-valuation \(>D\), the trace is in \(U_B^{>D/2}-1\), and the conductor ideal of \(\psi_B\Tr_{M/B}\) is \(\pp_M^{1-j}\). For the second use induction on the rank. For direct sums the first inequality controls the difference of the mixed products. If the inducing field \(P=M\), restriction gives \(V\oplus V^\sigma\) with raw coefficient \(\Tr C+N\ell\). The omitted terms \(rk\Tr\ell+\binom r2 k^2\) meet the asserted bound. For distinct ramified \(P,M\) whose compositum is unramified over each, \(i=j\); the two upper raw coefficients are unchanged by unramified restriction, and the character of \(PM/M\) has coefficient zero. This leaves precisely the same terms.

For a totally ramified biquadratic compositum \(P'=PM\), put \(j_P=j(P'/P)\), \(i_M=j(P'/M)\). Transitivity of the different gives \(2i+j_P=2j+i_M\), and \(j_P\le\max(j,2j-i)\) by upper numbering for the quadratic character after restriction to \(P\). The two raw normalizers on \(P'\) may be made identical by a unit adjustment. Write \(\Delta\ell,\Delta C\) for the upper raw coefficients minus the old ones from \(P\). We apply the determinant bound and the rank-\(\le2\) induction hypothesis over \(P\), with depth \(2D-i\); multiplication by \(a_P,a_P^2\) gives
\begin{equation*}
\fitmath{.987\linewidth}{v_{P'}(\Delta\ell)\ge-2D-i-j_P,\qquad
 v_{P'}(\Delta C)\ge-6D-i-j_P .}
\end{equation*}
The two traces \(\Tr\Delta C,\Tr(\ell^\sigma\Delta\ell)\) have \(M\)-valuation at least \(-3D-j+i/2\), since \(\Tr_{P'/M}\pp_{P'}^u\subset\pp_M^{\lceil(u+i_M)/2\rceil}\). The norm of \(\Delta\ell\) has valuation at least \(-2D-i-j_P\ge-3D-j\). For the new raw coefficient \(k'\) of \(\kappa_{P'/M}\), the determinant bound with \(D=i\) gives \(v_M(k'-k)\ge-i-j\) directly by the same norm argument on \(U_M^{i+1}\), also when \(j>i\). In \(k'\Tr\ell'-k\Tr\ell\) the first factor change is multiplied by a term of grade \(\ge-2D\), and \(k\Tr\Delta\ell\) is of grade \(\ge-D-j-3i/2\). Both the linear and the square error in \((k')^2-k^2\) meet \(-3D-j\), using \(i,j\le D\). This proves the bound. If \(P/B\) is unramified and \(M/B\) ramified,
the extension over \(P\) has break \(j\), the one over \(M\)
is unramified and \(k=k'=0\). Now the orders of the raw
differences are at least \(-D-j,-3D-j\), respectively, and
the old \(\ell\) has order at least \(-2D\) upstairs. Thus the
mixed trace has order at least \(-3D-j\), and the norm error
at least \(-2D-2j\ge-3D-j\).
When \(M/B\) is unramified, determinant linearizers are unchanged
by unramified norm pullback, since the nonlinear terms on
\(U_M^{>D/2}\) have order \(>D\).
A ramified inducing field then remains ramified with the same break,
and \(\ell,C,k\) pull back unchanged by induction on rank.
If the inducing field splits, \(k=0\) and the sum rule gives
\(\Tr C+N\ell\) exactly. This gives compatible choices over
arbitrary finite unramified extensions by the same argument.

\emph{The test over a field of odd degree.}
Unramified twists may be used to give both inputs finite image.
Indeed a Frobenius power centralizing the finite inertia image acts
by a scalar on each irreducible. In the relative factor an unramified
twist of \(Y\) contributes equal powers in the numerator and the
determinant term, since \(T\) dominates both. A twist of \(T\)
cancels by rank zero. Take \(B/F\) fixed by a Sylow 2-subgroup of a
common finite image of \(Y,T\), and use \(\psi_B=\psi_F\Tr_{B/F}\),
of conductor ideal \(\pp_B\). Put \(D=e(B/F)d,\ t_B=e(B/F)t\); \(B/F\) is tame of odd degree. If \(T_B\) is irreducible choose an inducing quadratic \(M/B\) of least break \(j\) and write \(T_B=\Ind\nu\). Then \(j\le2t_B/3\). For a positive \(j\), the conductor formula gives \(H=\Sw_M\nu=2t_B-j\). If \(H<2j\), \(\nu^\sigma/\nu\) is nontrivial of order two: for every \(v\in M^\times\), \(\sigma(v)/v\in U_M^j\) and \((U_M^j)^2\subset U_M^{2j}\) since \(j\le v_M(2)\). Hence the projective extension is biquadratic. Over \(M\) its break is \(\le H-j<j\), by applying \(\sigma(1+x)/(1+x)\) to positive units, with the unramified possibility included. Indeed if \(\nu^\sigma/\nu\) is nontrivial quadratic,
the projective image of \(W_M\) has order two and an element
outside \(W_M\) is antidiagonal with scalar square. Thus the
projective group has order four and exponent two. Choose an
upper number strictly between \(\max(0,H-j)\) and \(j\).
Below \(j\) the change of upper numbering for \(M/B\) is
the identity. The image of this ramification group therefore
meets the projective image of \(W_M\) trivially and surjects
onto \(\Gal(M/B)\). Its order is two. The quadratic field
fixed by this subgroup in the projective extension has smaller
break. Restriction there has cyclic projective image and splits
into lines, so this field also induces \(T_B\), a contradiction. This proves the inequality.

Suppose first \(j\le D\) and \(M/B\) is ramified. The break \(2t_B-j\) of \(\nu\) exceeds \(3(2D-j)/2\). Write \(b_\nu=a_M c_\nu\) for its raw ordinary coefficient, of valuation \(-2t_B\). The scalar theorem over \(M\) and induction in rank zero give \(w_B(W(Y_B)T_B)=\psi_B\Tr_{M/B}(a_M^2 A_{Y_M}/b_\nu)\). The raw restriction inequality permits replacement of the numerator by \(A_{Y_B}\), since the quotient error has \(M\)-valuation \(>-j\). For \(j>D\), \(2t_B-j\ge4t_B/3>2D\) while \(Y_M\) has depth at most \(D\). Strict determinant-relative stability over \(M\) gives one, and \(v_B(\Tr b_\nu^{-1})\ge\lceil t_B+j/2\rceil>2D\) gives the same phase. In the unramified inducing case use exact raw covariance and the scalar law at \(t_B>3D/2\). In the split case both lines have break \(t_B\), since tame restriction preserves the top wild group; apply the scalar theorem twice. The reciprocal in that case is the sum of the two inverse linearizers.

\emph{Descent of the coefficient.}
For either ground representation \(Z\) write \(d_Z\) for its depth,
\(e=e(B/F),\ D_Z=e d_Z\), and \(b=[B:F]\).
The Galois closure of \(B/F\) is unramified over each conjugate
of \(B\). Indeed over the maximal unramified extension a tame
extension of ramification index \(e\) is obtained by adjoining
an \(e\)-th root of a uniformizer. By unramified covariance all
conjugates of \(A_{Z_B}\) represent the same scalar profile in the
closure. Testing all linearizers at height \(\lfloor3D_Z/2\rfloor+1\)
shows that their differences have valuation at least
\(-\lfloor3D_Z/2\rfloor\). The reciprocal shell generates its ideal
additively, since differences of units generate the maximal ideal.
Thus
\[
 A_Z=b^{-1}\Tr_{B/F}A_{Z_B},\qquad
 v_B(A_{Z_B}-A_Z)\ge-\lfloor3D_Z/2\rfloor ,
 \qquad v_F A_Z\ge-2d_Z .
\]
For a ground character of height \(H>3d_Z/2\) and coefficient \(c\),
its norm pullback has height \(eH\) and coefficient \(c\) for
\(\psi_B\). On increments of order \(>eH/2\) the linear norm term
is the trace and all higher terms have ground order \(>H\).
Apply Lemma~\ref{lem:loc-signed-descent} with high input
\(\chi\) and lower virtual representation \(W(Z)\). Its rank
is zero, its determinant is one and its largest break is at
most \(d_Z<H\). Thus
\[
 w_F(W(Z)\chi)^b=w_B(W(Z_B)\chi_B)
              =\psi_F(b A_Z/c).
\]
As \(b\) is odd and \(\psi_F(A_Z/c)\) has two-power order,
\eqref{eq:calculation-341} gives the ground scalar law.
In particular this construction is independent of the chosen
extension modulo \(\pp_F^{-\lfloor3d_Z/2\rfloor}\).

\emph{Comparison with the actual quadratic coefficient.}
We spell out why the preceding \(A_T\) agrees with the signed
compact determinant to the needed precision, also after a
scalar shift. If \(V\) has rank \(r\) and \(\mu\) is a character,
then in the representation ring
\[
 W(V\mu)=\mu W(V)+
 W\big(\mu^{\oplus(r-1)}\oplus\mu\det V\big).
\]
For a common break bound \(D_0\) and a linearizer \(b_\mu\)
of \(\mu\), a representative of the resulting scalar profile is
\[
 A_V+(r-1)b_\mu L_V+\binom r2 b_\mu^2 .
\]
Indeed the first term uses \(c+b_\mu\) in place of \(c\) on a
twist of height \(H>3D_0/2\). Replacing the denominator by \(c\)
costs order at least \(2H-3D_0>0\). The other terms follow from
the sum rule for lines. This is exactly the translation of the
second elementary symmetric coefficient under a scalar shift.

For the twist-minimal quadratic core with coefficient \(G_0\) we
may use \(\tr G_0,\det G_0\) for the two linearizers of determinant
and high profile, respectively. In the unramified inducing case
this is the trace and norm calculation with \(k=0\). For a
depth-zero core an integral regular \(G_0\) gives zero phase at
positive heights, as also follows from
\cite[4.6]{DeligneHenniart}. In the ramified case put
\(S_0=\tr G_0,\ E_0=\det G_0\). The ordinary field law restricts
to the trace linearizer on the centre. The period-two standard
integral in the proof of Lemma~\ref{calcs:D1.2}, before any
arithmetic quadratic comparison, gives on dividing by the
determinant twist the two low-label arguments
\(1+S_0/c,\ 1+G_0/c\), the latter with inverse exponent.
Their combined phase is
\((S_0^2-\Tr(G_0^2))/c=2E_0/c\).
The high character has argument
\((1+S_0/c)/(1+S_0/c+E_0/c^2)\), of phase \(-E_0/c\).
Indeed the low increments have order at least \(H-D_0>D_0/2\)
in ground units, and the high increment has order
\(\ge2(H-D_0)>H/2\). The error again has order at least
\(2H-3D_0\). This proves the required positive sign.

Taking \(D_0=t\) and \(r=2\) gives the trace and determinant of
\(\beta_\tau=G_0+b_\mu\) for the actual test. By the reciprocal
shell argument over \(F\) and the descent precision over \(B\),
\[
 v_B(A_{T_B}-\det\beta_\tau)\ge-3t_B/2 .
\]
The compact trace likewise linearizes \(\det T_B\) by the tame
norm calculation. These bounds are unchanged if a permitted
ordinary representative of the test is altered by order
\(\ge-t/2\) in ground units, by the trace and determinant expansions.

For an irreducible \(T_B=\Ind\nu\), put \(l=\Tr b_\nu,\ n=N b_\nu\). Its scalar coefficient is \(n+kl\) and \(k+l\) is ordinary for its determinant. Thus \(v_B(\tr\beta_\tau-k-l)\ge-t_B/2\). We have \(v_B n=v_B\det\beta_\tau=-2t_B,\ v_B l\ge-t_B+j/2\) for ramified \(M\); for unramified \(M\) take \(j=0,\ k=0\). The estimates above give
\begin{equation*}
\fitmath{.987\linewidth}{v_B\!\left(\frac{l}{n}
       -\frac{\tr\beta_\tau}{\det\beta_\tau}\right)
 \ge \min(2t_B-j,3t_B/2)\ \ge\ 4t_B/3>2D .}
\end{equation*}
Indeed \(v_B(kl)\ge-t_B-j/2\), so replacing \(n\) by \(\det\beta_\tau\) costs at worst the displayed precision, and replacing \(l\) by \(\tr\beta_\tau\) costs at most the \(k\)-term and the determinant-linearizer error. The second fraction is \(\tr(\beta_\tau^{-1})\). For a split test, \(l\) is the sum and \(n\) the product of its two ordinary coefficients, with the same calculation and \(k=0\). Since \(v_B A_{Y_B}\ge-2D\), the substitution preserves the phase. The difference between \(A_{Y_B}\) and the trace mean also has trivial phase after multiplication by this reciprocal, whose valuation is \(\ge t_B\). Finally apply Lemma~\ref{lem:loc-signed-descent}
to \(T,W(Y)\). Here \(d<t\), \(\dim W(Y)=0\) and
\(\det W(Y)=1\). The trace over \(B/F\) gives the \(b\)-th
power of the claimed phase, since \(\tr(\beta_\tau^{-1})\)
is defined over \(F\). Equation~\eqref{eq:calculation-341}
again descends the phase itself.
\end{proof}

\subsection{Induction and the scalar correction}

\begin{proposition}[Induction at sufficiently large odd Swan conductor]\label{calcs:D1.5-204-0}
Let \(F/\mathbf Q_2\) be finite and \(e=v_F(2)\). Every irreducible four-dimensional Weil representation of odd Swan conductor \(s>16e\) is induced from a character of a totally ramified quartic extension of \(F\). This is a sufficient bound and makes no existence assertion at the smaller conductors.
\end{proposition}
\begin{proof}
Let \(Y\) be such a representation of \(W_F\).

\proofstep{1}{Primitive quartics}\hypertarget{proofstep:3225403}{}  We first show that a primitive quartic of nonintegral depth has depth at most \(4e\). Write \(d=\Sw(Y)/4\). Pass to the unramified extension \(F'/F\) of degree four. It preserves all positive upper ramification groups. The determinant on \(F'^\times\) is the norm pullback of the ground determinant and is trivial on \(\mu_4(F')\). Indeed Frobenius acts on fourth roots of unity by the identity or inversion and the norm over four conjugates is one in either case. This determinant has a smooth fourth root: a smooth character trivial on the fourth roots factors through the fourth-power map, and the resulting character on the open finite-index subgroup of fourth powers extends to \(F'^\times\). Smoothness on the fourth powers follows from the openness of the power map onto its image, for instance by the logarithm on sufficiently deep units. Twist by the inverse root, obtaining a determinant-one representation \(R\). The twisting character has integral depth, so \(\operatorname{depth}R\ge d\). This also allows an arbitrary initial unramified twist of \(Y\).

For a primitive representation of dimension \(2^r\), the projective image of wild inertia is elementary abelian of order \(2^{2r}\), with nondegenerate commutator pairing taking values in \(\{1,-1\}\) \cite[\S3.1]{BHTame20}. Here is a direct argument for this input.
Up to an unramified twist the image is finite, since some
power of Frobenius centralizes the finite inertia image and
so acts by scalars. Write \(P\) for the wild image before
restriction. The isotypic summands for any normal subgroup
are permuted transitively, hence there is just one by
primitivity. In particular abelian normal subgroups are scalar.
The multiplicity space for \(P\) carries a projective action of
the tame quotient, by factoring each intertwiner as the tensor
of an intertwiner on the irreducible constituent and an operator
on the multiplicity space. The eigenspaces of a lift of the
cyclic tame inertia generator, tensored with the constituent,
are again permuted by the full group. Thus that lift is scalar.
Only a single Frobenius operator remains up to scalars, so
irreducibility forces multiplicity one.

Now put \(\bar P=P/Z(P)\), the projective image, and let
\(V=Z(\bar P)[2]\). Commutators of lifts pair \(V\) with
\(\bar P\) in \(\{\pm1\}\), since they are central and the
lifts of \(V\) have central squares. The radical on \(V\)
has abelian normal preimage, hence is zero. Therefore
\(\bar P=V\times V^\perp\). A nontrivial second factor would
supply a central involution outside \(V\), which is impossible.
Each noncentral element has trace zero by conjugation to its
negative. Character orthogonality gives
\(|\bar P|=(2^r)^2\).

The projective wild group and its pairing persist after unramified restriction and a scalar twist. Let \(T/F'\) be the maximal tame subextension of the finite projective kernel field of \(R\), so the projective image of \(W_T\) is this wild group. The linear image of \(R\) is finite because the projective image is finite and the scalar kernel in \(\SL_4\) is finite. For \(g\in R(W_T)\) with nontrivial projective image, \(g^2\) is scalar and some group element conjugates \(g\) to \(-g\) by the pairing. The eigenvalues are therefore \(\lambda,-\lambda\), each with multiplicity two. The determinant gives \(\lambda^4=1\). Scalars in \(\SL_4\) also have square in \(\{I,-I\}\). Consequently \(R(W_T)/\{I,-I\}\) is elementary abelian.

Let \(E/T\) be the field cut out by this elementary abelian quotient. Every quadratic character of \(T\) has break at most \(2e_T\), where \(e_T=v_T(2)\). The characters of the quotient separate its elements, so its last upper break is at most \(2e_T\). The remaining image over \(E\) has order at most two, and is trivial above \(2e_E\). For \(u>4e_T\), the inverse Herbrand function satisfies \(\psi_{E/T}(u)\ge e(E/T)(u-2e_T)>2e_E\), because its slope after the last break is \(e(E/T)\). Also \(W_T^u\subset W_E\), so \(W_T^u=W_E^{\psi_{E/T}(u)}\) acts trivially. Tame restriction multiplies positive depths by \(e(T/F')\). We conclude that \(d\le\operatorname{depth}R\le4e\). In particular a primitive quartic of odd Swan has \(s\le16e-1\).

\proofstep{2}{A quadratic inducing field with a primitive block}\hypertarget{proofstep:3228359}{}  If \(Y\) is imprimitive, either it is induced from a character of a quartic field or \(Y=\Ind_{P/F}V\) for a quadratic field and an irreducible rank-two \(V\). Unramified \(P/F\) gives even Swan. For ramified \(P/F\) with break \(j\), the induction formula gives \(s=\Sw_P(V)+2j\). Thus \(\Sw_P(V)\) is odd. The primitive rank-two bound is \(\Sw_P(V)\le6e_P-1\). As \(e_P=2e\) and \(j\le2e\), a primitive \(V\) again gives \(s\le16e-1\). If \(V\) is induced from a character, transitivity of induction gives the asserted quartic field. Finally the conductor formula for induction from a character of a quartic field makes its positive Swan divisible by the residue degree in the irreducible ramified case \cite[Chapter~VI, \S2, Proposition~4 and its Corollary]{SerreLF}. The oddness of \(s\) forces that degree to be one.

Here is a local verification of the primitive rank-two bound used in this argument. Start over a dyadic field \(k\) with odd Swan. Pass to its unramified quadratic extension to take a square root of the determinant as above. The original half-integral depth is at most the new depth. Over the tame field \(T\) attached to the projective kernel \(K\), the projective group of \(K/T\) is the four-group. Its determinant-one inverse image is quaternion of order eight: noncentral elements have two opposite eigenvalues with product one, hence square to \(-I\), and the commutator pairing is nondegenerate. For any quadratic intermediate \(H\), the representation over \(T\) is induced from a character \(\xi\) of \(W_H\) of order four. Its square is the character of \(K/H\), hence is the restriction of a quadratic character of \(T\). The extension \(H/T\) is ramified. Write \(j\le2e_T\) for its break, \(m=\Sw_H(\xi)\). If \(m\le2e_H\), then \(m+j\le6e_T\). If \(m>2e_H\), squaring on principal units gives \(\Sw_H(\xi^2)=m-e_H\), because \((U_H^a)^2=U_H^{a+e_H}\) for \(a>e_H\). Restriction of the quadratic character of \(T\) gives \(m-e_H\le\psi_{H/T}(2e_T)=4e_T-j\). Again \(m+j\le6e_T\). The Swan over \(T\) is \(m+j\), and tame restriction scales the positive depth by the relative ramification index. Descending this estimate and using oddness gives \(\Sw_k(V)\le6e_k-1\).

Thus in the odd-Swan problem a primitive quartic or an induction of a primitive quadratic requires \(s<16e\).
\end{proof}

\begin{proposition}[Compact and Weil candidates at high odd Swan conductor]\label{calcs:D1.5-204-6063}
At odd Swan conductor \(s>16e\), an odd quartic compact type gives an irreducible character-induced Weil candidate with the same determinant, Swan conductor, and prescribed ordinary character on the midpoint unit group. The construction has choices; identifying equivalent presentations and fixing all signed factors are additional requirements for a correspondence.
\end{proposition}
\begin{proof}
Let \(F/\mathbf Q_2\) be finite, put \(e=v_F(2)\), and take any odd \(s>16e\). Let \((\beta,\Lambda)\) be an odd quartic compact type, \(D=F[\beta]\), \(v_D(\beta)=-s\), and \(m=(s+1)/2\). Put \(\delta=v_D(\mathfrak D_{D/F})\), \(w=\delta-3\), and let \(\Delta_{D/F}\) be the determinant of the permutation representation on the four embeddings of \(D\). Write \(\Lambda_D=\Lambda|_{D^\times}\), and use a ground additive character of conductor ideal \(\pp_F\).

The quantity \(w\) is the Swan conductor of the permutation representation. One has \(0\le w\le8e\). Indeed for a uniformizer with Eisenstein polynomial the terms in its derivative have distinct valuations modulo four. The leading term has valuation \(3+4v_F(4)=3+8e\), giving the upper bound on \(\delta\). If \(b\) is the largest upper break of the permutation action, then \(2b\le w\). Each nontrivial upper group is normal in the transitive permutation group, and its orbits have equal size. It therefore has at most two orbits on four embeddings. Its fixed space in the permutation representation has codimension at least two throughout \(0<u<b\). Integrating proves the inequality. In particular \(s/4>b\). See \cite[Chapter~III, \S6, Proposition~13]{SerreLF}.

Choose a smooth character \(\mu_D\) of \(D^\times\) restricting to \(\Delta_{D/F}\) on \(F^\times\) and trivial on \(U_D^{8e+1}\), where \(U_D^j=1+\pp_D^j\). Such a choice exists for every \(D\), independently of \(s,\beta,\Lambda\): the intersection of \(U_D^{8e+1}\) with \(F^\times\) is \(U_F^{2e+1}\), which every quadratic character kills. The compatible prescription on \(F^\times U_D^{8e+1}\) extends across the finite quotient in \(D^\times\). Set
\begin{equation*}
\fitmath{.987\linewidth}{\theta=\Lambda_D\mu_D,\qquad Y=\Ind_{W_D}^{W_F}\theta .}
\end{equation*}
The determinant formula for induction and local reciprocity give \(\det Y=\omega_\Pi\). Since \(m\ge8e+1\), \(\theta\) has the ordinary character \(1+x\mapsto\psi_D(\beta x)\) on \(U_D^m\), where \(\psi_D=\psi_F\circ\Tr_{D/F}\) has conductor ideal \(\pp_D^{1-w}\). Now \(n=s-w\ge m\), so \(\theta\) has exact Swan \(n\). The induction formula gives \(\Sw_F(Y)=s\). Above \(b\) every upper group fixes the four inducing lines as subspaces. Their characters on these groups are conjugate under \(W_F\), so they become trivial at the same break. Some action must persist beyond \(b\) since \(s>4b\). The fixed space under any such group is the sum of the lines on which it acts trivially, hence is zero or the whole space. This gives the single break \(s/4\). A constituent of dimension \(d'\) then has integral Swan \(d's/4\), forcing \(4\mid d'\). Thus \(Y\) is irreducible.

Conversely, every irreducible Weil representation of this Swan has a presentation of this form for some compact type. Indeed it is \(\Ind_{D/F}\theta\) by the preceding theorem. The character \(\theta\) has Swan \(n=s-w\). Its restriction to \(U_D^m\) is linear because \(2m>n\), so it has an ordinary coefficient \(\beta\) for \(\psi_D\). The last nontrivial grade \(n\ge m\) forces \(v_D(\beta)=-s\). Coprimality with four gives \(F[\beta]=D\), since the valuation of an element in a proper subfield would be divisible by its ramification index in \(D\). In the regular embedding of \(D\), use the field-unit character \(\theta\mu_D^{-1}\) and the ordinary matrix character \(1+X\mapsto\psi_F(\tr(\beta X))\) on \(1+\frP^m\), where \(\frP\) is the radical of the full-chain order. The two agree on their intersection. The field character is defined on \(D^\times\), which normalizes the matrix character. Their product on \(D^\times(1+\frP^m)\) is the odd minimal simple type in the compact classification used below. Its compact induction has Swan \(s\) and central character \(\det Y\).

This constructs compatible presentations in both directions at every such conductor, including quartic defining fields with no quadratic intermediate field. It matches the determinant, Swan and character on \(U_D^m\). Both \(\mu_D\) and the presentations have choices. Identifying equivalent presentations and selecting the character correction with the prescribed signed factors still require proof before this gives a correspondence.
\end{proof}

\begin{lemma}[Scalar comparison outside the correction interval]\label{calcs:D1.5-204-10351}
In the high odd-Swan construction, put
\(B=\max(2w,\Sw_D\mu_D)\le16e\). For a scalar character \(\chi\)
of Swan conductor \(h\), the central factors satisfy
\[
\begin{aligned}
 w_F(Y\chi)&=w_F(\Pi\chi) &&\text{if }4h-s>B,\\
 \frac{w_F(Y\chi)}{w_F(Y)}&=\frac{w_F(\Pi\chi)}{w_F(\Pi)}
        &&\text{if }s-4h>B.
\end{aligned}
\]
The lower range therefore requires one absolute standard sign.
\end{lemma}
\begin{proof}
Write \(\Delta=\Delta_{D/F}\), \(r_\mu=\Sw_D\mu_D\),
\(Y=\Ind_{D/F}\theta\) and \(h=\Sw_F\chi\). We compare the factors
\(w_F\) at the central point. Unramified absolute-value twists
reduce the calculation to unitary inputs. Since the conductor
exponents agree, equality at the central point gives equality
of the full signed scalar gamma factors.

For a wild scalar let \(c\) be its ordinary coefficient on \(U_F^{\lfloor h/2\rfloor+1}\), so \(v_F(c)=-h\); take \(c=0\) for a tame or unramified lower twist. Put \(\chi_D=\chi\circ N_{D/F}\). The stationary sum used below follows directly from the Tate integral. If a character on \(U_D^a\) has ordinary coefficient \(z\), averaging the integral over that group forces its additive integration variable \(y\) to satisfy \(v_D(y-z)\ge1-w-a\). When \(v_Dz=-l\), this is \(y\in zU_D^{l+1-w-a}\), provided the latter exponent is positive. On writing \(y=z(1+x)\) the remaining unit phase for a character \(\eta\) is \(\eta(1+x)^{-1}\psi_D(zx)\), multiplied by the endpoint \(\eta(z)^{-1}\psi_D(z)\). Characters with the same shell and the same \(a\) have the same measure and normalization.

For the lower twists put \(k=m-w\). The two endpoints for \(\theta\) and \(\theta\chi_D\) are \(\beta,\beta+c\), both of valuation \(-s\). They use \(a=m\) and the remaining variable ranges over \(U_D^k/U_D^m\). We check the change of unit phase. The assumption \(s-4h>2w\) gives \(k>2h\). For \(x\in\pp_D^k\) all elementary terms of \(N(1+x)\) of degree at least two have \(F\)-valuation at least \(\lceil k/2\rceil>h\). Moreover
\begin{equation*}
\fitmath{.987\linewidth}{\Tr_{D/F}(\pp_D^k)=
 \pp_F^{\lfloor(k+\delta)/4\rfloor}
 =\pp_F^{\lceil m/4\rceil},
 \qquad \lceil m/4\rceil>h/2 .}
\end{equation*}
Thus \(\chi_D(1+x)=\psi_D(cx)\), including on \(U_D^m\), and the two unit phases agree. The compact odd-type formula at either endpoint is its inverse compact field character times its additive character. It follows by the Godement--Jacquet transform on \(1+\frP^m\): the dual support at \(z=\beta\) or \(\beta+c\) is \(z+\frP^{1-m}=z(1+\frP^m)\). The low scalar acts there with the ordinary coefficient \(c\), as the determinant terms beyond the trace have valuation \(>h\). The residual discrepancy between the two ratios is \(\mu_D(1+c/\beta)^{-1}=1\), since \(v_D(c/\beta)=s-4h>r_\mu\) in the wild case. This proves the lower identity.

For an upper twist take \(a=2h+1\). On \(U_D^a\), the norm expansion and the trace ideal give \(\chi_D(1+x)=\psi_D(cx)\), since the terms past the trace have valuation \(>h\) and the trace has valuation \(>h/2\). As \(a\ge m\), the ordinary coefficients for \(\chi_D,\theta\chi_D\) are \(c,c+\beta\) of valuation \(-4h\). Both Tate sums have the same remaining group, starting at \(k'=2h-w\). Now \(4h-s>2w\) implies \(k'\ge m\). Their unit phases cancel because \(\theta(1+x)=\psi_D(\beta x)\) there. Hence
\begin{equation*}
\fitmath{.987\linewidth}{\frac{w_D(\theta\chi_D)}{w_D(\chi_D)}
 =\theta(c)^{-1}\Lambda_D(1+\beta/c)^{-1}
   \chi_D(1+\beta/c)^{-1}\psi_D(\beta).}
\end{equation*}
Here \(\mu_D(1+\beta/c)=1\) by \(4h-s>r_\mu\). Put \(R=\Ind_{D/F}\mathbf 1\). The inequalities \(s>2w,\ 4h-s>2w\) give \(h>w\ge2b\), with \(b\) the largest break of \(R\). The exact determinant evaluation in the proof of Lemma~\ref{lem:loc-signed-descent} for \(R-4\) gives \(w_F(R\chi)/w_F(\chi)^4=\Delta(c)^{-1}\). Multiplying by the displayed expression and using \(\theta(c)=\omega_\Pi(c)\Delta(c)\) gives \(w_F(Y\chi)/w_F(\chi)^4\). The same expression with \(\omega_\Pi(c)^{-1}\) is the compact high scalar factor. To verify it directly, compare the Godement--Jacquet test on \(1+\frP^{2h+1}\) for \(\Pi\chi\) with that for the spherical principal series of four trivial characters twisted by \(\chi\). The dual supports are \((c+\beta)(1+\frP^{2h})\) and \(c(1+\frP^{2h})\). On the common unit variable the extra matrix character is \(\psi_F(\tr(\beta X))\), since \(2h\ge m\). It cancels the change of additive phase. The endpoint quotient is precisely \(\omega_\Pi(c)^{-1}\Lambda_D(1+\beta/c)^{-1}\chi_D(1+\beta/c)^{-1}\psi_D(\beta)\). Both endpoint determinants have the same valuation. This proves the absolute upper identity. See \cite[Theorem~4.6 and Lemma~4.7]{DeligneHenniart}.

\proofstep{1}{Absolute root from the residual Tate sum}\hypertarget{proofstep:3241081}{}  Its correction has an explicit form independent of the length of the Swan stratum. With \(k=m-w\), set
\begin{equation*}
\fitmath{.987\linewidth}{\mathfrak g=q^{-w/2}
      \sum_{1+x\in U_D^k/U_D^m}\theta(1+x)^{-1}\psi_D(\beta x).}
\end{equation*}
The term is independent of the coset representative by the ordinary character and \(k+m=s+1-w\). The power of \(q\) follows from the conductor exponent \(2m-w\) in the Tate sum. If \(\lambda_{D/F}\) denotes the induction constant for the chosen additive character, then
\begin{equation*}
\fitmath{.987\linewidth}{\frac{w_F(Y)}{w_F(\Pi)}
                 =\lambda_{D/F}\,\mu_D(\beta)^{-1}\mathfrak g .}
\end{equation*}
The quotient has \(q^w\) terms, with \(w\) the wild different of the defining field. When \(m\ge2w\), the underlying group is the additive group \(\pp_D^k/\pp_D^m\). Its phase \(Q(x)\) is quadratic with nondegenerate polar form \(\psi_D(\beta xy)\): the character ratio is \(\theta(1+xy/(1+x+y))\), where \(2k\ge m\), and the denominator correction is invisible since \(3k\ge s+1-w\). The annihilator of \(\pp_D^k\) for this pairing is \(\pp_D^m\). The condition \(m\ge2w\) holds for all these fields as soon as \(s\ge32e-1\). The general task is to select the correcting character and identify this normalized Gauss sum, then establish the scalar identities for \(|4h-s|\le B\) and the remaining rank-two comparisons.

For rank-two \(T\) the arithmetic target has no square-root ambiguity once \(\theta\) is fixed. The projection formula and induction in dimension zero give
\begin{equation*}
\fitmath{.987\linewidth}{\frac{w_F(Y\otimes T)}{w_F(Y)^2}
       =\frac{w_D(\theta\otimes T|_{W_D})}{w_D(\theta)^2}.}
\end{equation*}
This is an exact signed target for the compact rank-two identity. The displayed formula alone does not establish that identity.
\end{proof}

\begin{proposition}[The absolute sign for quartic fields without a quadratic subfield]\label{calcs:D1.5-204-17085}
Suppose the quartic defining field has no quadratic intermediate field and \(s>36e\) is odd. There exists an irreducible character-induced parameter with the prescribed determinant and untwisted standard factor whose signed scalar factors agree simultaneously for every twist satisfying \(|4\Sw\chi-s|>12e\). No uniqueness is asserted here.
\end{proposition}
\begin{proof}
Let \(D=F[\beta]\) be the defining field of the compact type.
We correct the standard root by a character trivial on the group
supporting the residual Gauss sum. The same correction will serve
for all the twists in the stated range.

First, \(\Delta_{D/F}\) is unramified and \(w=\delta-3\le6e\). In the normal closure the faithful permutation action on four embeddings is primitive because \(D\) has no intermediate field. Wild inertia is nontrivial since \(D/F\) is totally wildly ramified. Its orbits form a system of blocks, so it is transitive. A transitive 2-subgroup of \(S_4\) is a cyclic or Klein four-group, or a dihedral group of order eight. In the cyclic and dihedral cases its characteristic central subgroup of order two would supply two blocks for the whole normal closure group. Thus wild inertia is the regular Klein group, whose elements are even permutations. The rest of inertia has odd order modulo wild inertia, proving the sign character is unramified. The normal closure over its maximal tame subfield is elementary abelian, so each of its quadratic characters has break at most twice that subfield's absolute ramification index. Scaling back by the tame ramification index gives largest ground break at most \(2e\). The permutation augmentation has dimension three, whence \(w\le6e\).

Choose an unramified character \(\mu_0\) of \(D^\times\) that extends \(\Delta_{D/F}\) and has order dividing eight. It suffices to take a fourth root of \(\Delta_{D/F}(\varpi_F)\) as its uniformizer value. Put \(\theta_0=\Lambda_D\mu_0\). Since \(m\ge18e+1\), the previous calculation of \(\mathfrak g\) applies with \(m\ge2w\) and \(k=m-w\ge12e+1\). The normalized Gauss sum is an eighth root of unity. Indeed the additive group \(A=\pp_D^k/\pp_D^m\) is killed by four, since \(w\le v_D(4)=8e\). Denote the phase and its nonsingular pairing by \(Q,B_Q\). The relation \(1=Q(4x)=Q(x)^4B_Q(x,x)^6\) implies \(Q(x)^8=1\). The subgroup \(2A\) is isotropic and \(Q|_{2A}\) is a character. By perfection of the pairing choose \(x_0\in A\) with \(B_Q(x_0,y)Q(y)=1\) on \(2A\). Summing first on cosets of \(2A\) leaves \(x_0+(2A)^\perp=x_0+A[2]\). The normalized sum equals \(Q(x_0)\) times the normalized sum of \(Q(x)B_Q(x_0,x)\) on \(A[2]/2A\). The induced pairing there is nonsingular. On this elementary two-group split off nonalternating nonsingular lines and then alternating planes. Each line has normalized sum \((1\pm i)/\sqrt2\) and each alternating plane has normalized sum \(1\) or \(-1\). This proves the eighth-root assertion for every residue field. The induction constant has fourth power one by self-duality of the permutation representation and the functional equation. It follows that \(u=\lambda_{D/F}\mathfrak g/\mu_0(\beta)\) lies in \(\mu_8(\mathbf C)\).

It remains to see which values a change of character can prescribe. In the finite abelian 2-group
\(D^\times/(F^\times U_D^{12e+1})\)
the class of \(\beta\) has order divisible by eight. Its valuation already gives order divisible by four. If \(\beta^4=a v\) for \(a\in F^\times\), \(v\in U_D^{12e+1}\), then \(v\) is a fourth power in \(D\): the square map takes \(U_D^j\) onto \(U_D^{j+4e}\) for \(j>4e\), and this can be applied twice. Consequently \(D\) would contain a fourth root of \(a\). But \(v_F(a)=-s\) is odd, so its square root generates a quadratic intermediate field, a contradiction. The quotient is a 2-group because the residue fields coincide and the valuation index is four.

There is therefore a character \(\alpha\) of this quotient with \(\alpha(\beta)=u\), by extension from its cyclic subgroup generated by \(\beta\). Set \(\mu_D=\mu_0\alpha\), \(\theta=\Lambda_D\mu_D\). This fixes the determinant, leaves the Gauss sum unchanged since \(k\ge12e+1\), and gives \(\mu_D(\beta)=\lambda_{D/F}\mathfrak g\). The induction still has Swan \(s\) and is irreducible by the same single-break argument, since the correction kills \(U_D^m\) and \(s/4>2e\). The absolute standard roots agree. In the scalar comparison above only triviality of \(\mu_D\) on \(U_D^m\) and the bound \(B=\max(2w,\Sw_D\mu_D)\) were used. Here \(B\le12e\), proving the assertion for every indicated twist. This argument selects a correction with the prescribed factors. For \(|4h-s|\le12e\) we must still distinguish the parameters by the signed tests. See Proposition~\ref{calcs:D1.48}--\ref{calcs:D1.49} for the high-conductor case.
\end{proof}

\subsection{Primitive tests and Fourier compatibility}

\begin{lemma}[Primitive tests outside the residual scalar interval]\label{calcs:D1.5-204-21984}
For the absolute-sign parameter over a quartic field without a quadratic intermediate field at odd \(s>36e\), every primitive twist-minimal rank-two test has the correct signed factor. The same holds for its scalar translate \(\chi T_0\) when \(|4\Sw\chi-s|>12e\). The general multiplicative relations among the residual scalar values are a separate assertion.
\end{lemma}
\begin{proof}
Let \(T_0\) be a primitive twist-minimal rank-two test, put
\(h=\Sw_F\chi\), and retain the parameter just constructed. We have
\(t_0=\Sw(T_0)/2\le3e-\tfrac12\). Write \(d=s/4\),
\(\lambda=\max(d,h)\), \(\Omega=\det T_0\). 
\proofstep{1}{A relative compact identity}\hypertarget{odd-relative-compact}{}
We give the compact calculation also at the boundary used later
in Proposition~\ref{calcs:D1.7}. It applies to any odd-Swan
quartic type. Let the minimal quadratic core have positive
half-integral depth \(t_0\), field \(H\), coefficient \(C_0\)
and actual label \(\vartheta_0\). Put
\(p=\Tr_{H/F}C_0,\ n=N_{H/F}C_0,\ \Omega=\vartheta_0|_{F^\times}\).
For \(c=c_\chi\), zero for \(h=0\), put \(z_0=\beta+c\),
\(\Xi=\Lambda_D(\chi\circ N_{D/F})\) and
\(P(W)=N_{D/F}(z_0+W)\).
Whenever \(2\lambda\ge3t_0\) we have
\[
 \frac{w_F((\Pi\chi)\times\tau_0)}
      {w_F(\Pi\chi)\,w_F(\Pi\chi\Omega)}
 =\Xi\!\left(1+\frac{n}{z_0(z_0+p)}\right)^{-1}
  \vartheta_0\!\left(\frac{P(p)}{P(C_0)}\right)
 =\psi_F\!\left(n\Tr_{D/F}(z_0^{-1})\right).
\]
Indeed \(p\) linearizes \(\Omega\) on ground depths \(>t_0/2\).
For \(h<d\), move \(\chi\) to the source, whose ordinary
coefficient is then \(z_0\) on \(1+\frP^m\) by the determinant
expansion. The first equality follows from
Lemma~\ref{calcs:D1.1} for a smaller test and the two standard
endpoints \(z_0,z_0+p\). The norm polynomial in the source
field is \(z_0(z_0+p)+n\), and the additive phases cancel.

For \(h>d\), apply the higher integral formula to \(\chi\tau_0\).
Here \(h>t_0\). With \(C=C_0+c\) the period-two and rank-one
standard integrals of Lemma~\ref{calcs:D1.2} give
\[
 \frac{w_F(\chi\tau_0)}{w_F(\chi)^2}
 =\frac{\psi_F(p)}{\vartheta_0(C)\chi(N_{H/F}(C/c))},
 \qquad
 \frac{w_F(\chi\Omega)}{w_F(\chi)}
 =\frac{\psi_F(p)}{\Omega(c+p)\chi(1+p/c)} .
\]
Substitute their fourth powers in the pair and standard formulas.
The two evaluations at \(C^4\) cancel, as do those at \((c+p)^4\).
Both additive numerators after division by \(w_F(\chi)^8\)
are \(\psi_F(2\Tr_{D/F}\beta+4p)\). The remaining high character
in the pair denominator is
\(\chi(N_{D/F}((z_0(z_0+p)+n)/c^2))\)
by transitivity of the two norms. In the product of the two
standard denominators it is \(\chi(N_{D/F}(z_0(z_0+p)/c^2))\).
This gives precisely the same two field arguments.

For the last equality measure orders in ground units.
The first increment has order at least \(2(\lambda-t_0)>\lambda/2\),
where \(\Xi\) is ordinary with coefficient \(z_0\). The second
has linear term \((p-C_0)\Tr_{D/F}(z_0^{-1})\).
It has order at least \(\lambda-t_0\ge t_0/2\), strictly above
\(t_0/2\) since this last number is outside \(\frac12\mathbf Z\).
The two linear phases have coefficients
\(-n\) and \(\Tr_{H/F}(C_0(p-C_0))=2n\), respectively,
against \(\Tr_{D/F}(z_0^{-1})\). The omitted orders are at
least \(2\lambda-3t_0\). At equality \(\lambda=d=s/4\).
The first error gains strictly since \(v_F(p)>-t_0\).
In the second, the degree-two terms involve
\(e_2(z_0^{-1})\) and \((\Tr_{D/F} z_0^{-1})^2\), both of
order strictly above \(2d\) since \(2d\) is half-integral.
Terms of degree at least three have order at least
\(3(d-t_0)-t_0>0\) after applying the coefficient. This proves
the relative identity without any comparison of standard factors.

\proofstep{2}{The separated tests}\hypertarget{odd-separated-tests}{}
Return to the primitive core of the lemma. Its minimum is
half-integral by the quadratic classification. On the arithmetic
side \(Y\chi\) has break \(\lambda>2t_0\), so the determinant
evaluation for \(T_0-1-\Omega\) gives one. The compact phase is
also one, since \(v_F(\Tr_{D/F}z_0^{-1})\ge\lambda>2t_0\).
Thus we need the two scalar factors at \(\chi,\chi\Omega\).
If \(4h<s-12e\), both heights are at most \(\max(h,3e)\)
and lie strictly below the interval. If \(4h>s+12e\), both
are \(h\). This proves the assertion without assuming agreement
at any inner scalar.

Also every genuine rank-two test of depth \(t>3s/8\) matches: all scalar tests of integral height \(h>3s/8\) are in the proved upper range, so their complete profile gives the shared coefficient in Lemma~\ref{calcs:D1.4}. Indeed their ordinary coefficients \(c\), of valuation \(-h\), range through all units at that grade, up to the precision of linearization. Thus equality of \(\psi_F(A_Y/c)\) and \(\psi_F(e_2(\beta)/c)\) for these heights gives \(A_Y-e_2(\beta)\in\pp_F^{-\lfloor3s/8\rfloor}\) by additive duality. At the other end, every genuine rank-two test with \(t<s/6\) and \(4\lceil t\rceil<s-12e\) matches as follows. These statements use the indicated tests of the already constructed parameter, independently of any uniqueness claim.

We detail the lower implication, also for use below when
\(s>6w\) and the correction kills \(U_D^{2w+1}\).
Write the test as \(\chi T_0\) with minimum depth \(t_0\le t\)
and \(h\le t\). For a core of odd Swan use the relative
calculation of \eqref{calc:19} with \(3t_0<2d\).
It requires the ordinary character at \(\beta+c_\chi\)
on \(U_D^m\), which follows from the norm expansion since
\(4h<s\). The calculation over the tame auxiliary field,
including the adjustment of the midpoint coefficient, precedes
any identification of the standard factors. Both required
scalar heights are at most \(t\). They are covered here by
the assumed gap, and in the later applications by full scalar
agreement.

For an unramified quadratic induction \(T=\Ind_{K/F}\xi\)
of depth \(t\), put \(D'=DK\) and use the compact identity
of step~\hyperlink{proofstep:3204449}{(4)} above. Compare
over \(K\) with the reference \(\xi=1\). On the arithmetic
side this reference gives the product of the two ground
standard factors at the trivial and unramified quadratic
characters, by induction with \(\lambda_{K/F}^4=1\).
On the compact side the reference is the same product by
multiplicativity, or directly by the sign
\((-1)^{v_{D'}\beta}=-1\).
The wild different over \(K\) is still \(w\).
The inducing character \(\theta\circ N_{D'/D}\) is ordinary
at \(\beta\) on \(U_{D'}^m\) since \(2m>s\).
As \(m-w>2t\), the lower Tate quotient over \(K\)
has unchanged residual phase. For an ordinary coefficient
\(C\) of \(\xi\) (integral at depth zero), its only possible
discrepancy from the compact quotient is the inverse of
\(\mu_D(N_{D'/D}(1+C/\beta))\). The valuation sign of
the compact label is trivial on this unit. The increment has
grade at least \(s-4t\), greater than \(12e\) here and
greater than \(2w\) in the later applications. This proves
the comparison also for these cores and their translates.

There is an intrinsic formulation of the outstanding scalar assertion. Fix the unramified \(\mu_0\) used above and \(Y_0=\Ind_{D/F}(\Lambda_D\mu_0)\). Put \(A=D^\times/(F^\times U_D^{12e+1})\). For each unitary scalar test \(\chi\), choose an ordinary coefficient \(c_\chi\) as above and set
\begin{equation*}
\fitmath{.987\linewidth}{z_\chi=[\beta+c_\chi]\in A,\qquad
          r_\chi=\frac{w_F(Y_0\chi)}{w_F(\Pi\chi)} .}
\end{equation*}
For every character \(\alpha\) of \(A\) put \(Y_\alpha=\Ind_{D/F}(\Lambda_D\mu_0\alpha)\). Then
\begin{equation*}
\fitmath{.987\linewidth}{\frac{w_F(Y_\alpha\chi)}{w_F(\Pi\chi)}
                    =r_\chi\,\alpha(z_\chi)^{-1}.}
\end{equation*}
For lower twists use the Tate shell at \(\beta+c_\chi\) with \(k=m-w\ge12e+1\). Its ordinary law on \(U_D^m\) follows by the norm expansion at that depth even when the gap is small. For upper twists the shell starts at \(k'=2h-w\ge12e+1\), since \(h>s/4>9e\) and \(w\le6e\). In both cases the value of \(\alpha\) is constant on the entire shell. Changing the representative \(c_\chi\) does not affect \(z_\chi\): the resulting root-factor ratio for every character of \(A\) is independent of that representative, and the characters separate the quotient. Equivalently, a change of the ordinary coefficient leaves \(\beta+c_\chi\) in the same stationary coset.

Consequently a correction of this bounded conductor matches
every scalar test if and only if the values \(r_\chi\) respect
all relations among the \(z_\chi\). Explicitly, for every finitely
supported family of integers \((a_\chi)\) satisfying
\(\prod_\chi z_\chi^{a_\chi}=1\), we must have
\(\prod_\chi r_\chi^{a_\chi}=1\).
Indeed this condition defines a character on the subgroup generated by the \(z_\chi\), and a character of a subgroup of a finite abelian group extends to the group. All upper tests with \(4h-s>12e\) have \(z_\chi=1,\ r_\chi=1\). All lower tests with \(s-4h>12e\) have \(z_\chi=[\beta]\) and the same \(r_\chi\) as the untwisted test. The required value at \([\beta]\) is realizable by the argument above. Thus the new relations to prove come only from \(|4h-s|\le12e\).

On the lower side of this interval the change of the residual phase itself has a uniform expression. Write \(x\in\pp_D^k\) and \(e_2(x)\) for the second elementary symmetric function of its four conjugates. Then
\begin{equation*}
\fitmath{.987\linewidth}{\frac{\psi_D(cx)}{\chi_D(1+x)}=\psi_F(-c\,e_2(x)).}
\end{equation*}
Indeed \(m\ge3w\), the trace term has valuation at least \(\lceil m/4\rceil>h/2\), and the second term has valuation at least \(\lceil k/2\rceil>h/2\). Terms of degree three and four have valuation at least \(\lceil3k/4\rceil>h\), since \(3(m-w)\ge2m>s-1\) and \(4h<s\). Applying the ordinary character of \(\chi\) to the norm proves the formula. Thus the lower residual Gauss sum is a deformation of the same nonsingular quadratic form by the trace polynomial \(c\,e_2(x)\). To extend the values to a character one must also check the multiplicative relation above for the whole interval. The Fourier relations of Lemma~\ref{calcs:D1.5-204-29786} give the additive constraints.
\end{proof}

\begin{lemma}[A common quadratic phase for the two scalar ranges]\label{calcs:D1.5-204-26925}
For a quartic field without a quadratic intermediate field and odd \(s>36e\), the lower and upper scalar corrections are given by nonzero quadratic Gauss sums. Their natural additive quotients have lengths \(w\) and \(w-1\), respectively. The quotients are independent of any undetermined scalar midpoint value.
\end{lemma}
\begin{proof}
Continue with \(D/F\) totally ramified quartic without a quadratic intermediate field, odd \(s>36e\), \(m=(s+1)/2\), \(k=m-w\), and the initial unramified correction \(\mu_0\). For \(d_0\in F\) set
\begin{equation*}
\fitmath{.987\linewidth}{f_{d_0}(x)=\psi_F(-d_0 e_2(x)),\qquad
 Q(x)=\Lambda_D(1+x)^{-1}\psi_D(\beta x).}
\end{equation*}
Write \(\mathcal G_L(P)=|L|^{-1/2}\sum_{x\in L}P(x)\) on a finite additive lattice quotient \(L\). For a test with ordinary coefficient \(c\), the discrepancies defined above have the following expressions:
\begin{equation*}
\fitmath{.987\linewidth}{\begin{aligned}
 h<s/4:\quad r_\chi
   &=\lambda_{D/F}\mu_0(\beta)^{-1}\,
        \mathcal G_{\pp_D^k/\pp_D^m}(Q f_c),\\
 h>s/4:\quad r_\chi
   &=\frac{\mathcal G_{L_h}(Q f_c)}{\mathcal G_{L_h}(f_c)},\qquad
        L_h=\pp_D^{\,2h+1-w}/\pp_D^{\,2h}.
 \end{aligned}}
\end{equation*}
The upper formula holds at both parities of \(h\), including when the scalar on its middle unit grade is not determined by the ordinary coefficient.

Below the quartic depth the preceding residual calculation gives
the first expression. The trace product in the polarization of
\(f_c\) vanishes since both traces have valuation \(>h/2\).
Thus the pairing for \(Qf_c\) is \(\psi_D((\beta+c)xy)\),
perfect on \(\pp_D^k/\pp_D^m\) since \(v_D(\beta+c)=-s\).

For the upper assertion use \(U_D^{2h}\) in the Tate integral. For \(y\in\pp_D^{2h}\) one has \(v_F(e_2(y))>h\). Only \(v_D(y)=2h\) needs explanation. In a normal closure all four conjugates have the same leading residue after division by \(y\): for a uniformizer \(z\) of \(D\), \(z^4/\varpi_F\) is a unit with ground residue, so every conjugate of \(z\) divided by \(z\) reduces to a fourth root of one. The residue characteristic is two. Unit residues of \(D\) are fixed as well. Thus the six leading products in \(e_2(y)\) cancel in the residue field. Higher elementary symmetric terms have valuation \(>h\). Also \(\Tr(\pp_D^{2h})\subset\pp_F^{\lfloor h/2\rfloor+1}\), since \(\delta=w+3\ge4\). This proves that \(\chi_D\) has the ordinary coefficient \(c\) already on \(U_D^{2h}\). As \(2h\ge m\), the corresponding coefficient for \(\theta_0\chi_D\) is \(\beta+c\). The cut starts at \(4h+1-w-2h=2h+1-w\), one grade deeper than with \(U_D^{2h+1}\). Thus the remaining quotient for either sum is precisely \(L_h\).

For \(x\in\pp_D^{2h+1-w}\) the trace lies in \(\pp_F^{\lfloor h/2\rfloor+1}\) by the trace ideal. The second elementary term has valuation \(>h/2\). The third and fourth terms have valuation \(>h\), since \(2h>3w\). Hence \(\psi_D(cx)/\chi_D(1+x)=f_c(x)\) on the whole support. The other phase is \(Q(x)f_c(x)\). The upper compact endpoint and the permutation factor cancel as in the preceding comparison. On \(L_h\) the polar form of \(f_c\) is \(\psi_D(cxy)\): the term \(\psi_F(-c\Tr x\Tr y)\) is one by the trace bound. This form is perfect by trace duality. The polar form of the numerator is \(\psi_D((\beta+c)xy)\), also perfect. Both normalized sums are consequently nonzero. The quotient proves the asserted independence of any undetermined scalar midpoint.
\end{proof}

\begin{lemma}[Fourier compatibility of the scalar prescriptions]\label{calcs:D1.5-204-29786}
The lower and upper scalar prescriptions admit a Fourier-dual description on one fixed finite additive group. Their values agree on each endpoint fibre and satisfy the resulting additive relations. These identities do not by themselves establish all multiplicative relations among the endpoints.
\end{lemma}
\begin{proof}
Put \(L=\pp_D^{m-w}/\pp_D^m\), \(G(P)=|L|^{-1/2}\sum_L P\), and retain the phase \(Q\) above. For \(u=c\) in the lower range and \(v=1/c\) in the upper range define
\begin{equation*}
\fitmath{.987\linewidth}{R_-(u)=\frac{G(Q\,\psi_F(-u e_2(x)))}{G(Q)},\qquad
 R_+(v)=\frac{G(Q)}{G(Q\,\psi_F(-v e_2(\beta x)))}.}
\end{equation*}
Then \(r_\chi=r_1 R_-(c)\) below the quartic depth, and \(r_\chi=R_+(1/c)\) above it. The classes to which these unit values belong are \(1+u/\beta\) and \(1+v\beta\), respectively. Both functions take value one at zero.

For the upper assertion Fourier invert \(Q\) on \(L\) using its perfect pairing \(B(x,y)=\psi_D(\beta xy)\). Explicitly
\begin{equation*}
\fitmath{.987\linewidth}{Q(x)=\frac{\sum_{y\in L}Q(y)^{-1}B(x,y)^{-1}}
              {\sum_{y\in L}Q(y)^{-1}} .}
\end{equation*}
The upper support \(L_h\) maps to \(L\) by reduction since \(2h\ge m\) and \(2h+1-w\ge m-w\). We evaluate the Fourier expansion on this image, without identifying the two quotients. For each \(y\in L\), take \(t=-\beta y/c\). Indeed
\(v_D(t)\ge m-w+4h-s=2h+1-w+(2h-m)\).
A change of \(y\) in \(\pp_D^m\) costs grade at least
\(m+4h-s\ge2h\), so its class in \(L_h\) is well defined. The polar character \(x\mapsto\psi_D(cxt)\) of \(f_c\) equals \(B(x,y)^{-1}\). Translation by \(t\) divides its Gauss sum by \(f_c(t)\), and \(f_c(t)^{-1}=\psi_F(c^{-1}e_2(\beta y))\). Inserting this in the upper quotient and taking the conjugate of the resulting Gauss sums proves the formula; the normalized numerator and denominator have modulus one. This explains why the same \(Q\) contains the type dependence on both sides.

Define the positive odd grades \(g_-(u)=v_D(u/\beta)\) and
\(g_+(v)=v_D(v\beta)\), with grade \(+\infty\) at zero.
For either choice of sign, write \(R=R_\pm\) and \(g=g_\pm\). Then
\[
\begin{aligned}
 R(t)&=1             &&\text{if }g(t)\ge2w-1,\\
 R(t+t')&=R(t)R(t') &&\text{if }g(t)+g(t')\ge2w-2.
\end{aligned}
\]
In particular all prescribed scalar values are single-valued on their classes in \(D^\times/(F^\times U_D^{12e+1})\).

Here are the details. In either numerator deformation write \(f_t(x)=\psi_F(-t e_2(\rho x))\), with \(\rho=1\) or \(\beta\), and let \(g=v_D(t\rho^2/\beta)\). Its polar character on \(L\) is \(\psi_D(t\rho^2 xy)\). In the lower case the two trace factors have valuation \(>h/2\) as above. In the upper dual case \(\Tr(\beta\pp_D^{m-w})\subset\pp_F^{\lfloor(4-m)/4\rfloor}\); the inequality \(h+2\lfloor(4-m)/4\rfloor\ge1\) follows from \(4h>s=2m-1\). Thus \(t\,\Tr(\rho x)\Tr(\rho y)\) is in \(\pp_F\) in both cases. Put \(j=m-(g+1)/2\). At grade \(j\), \(v_D(t\rho^2)+2j=0\); the six leading terms cancel in \(t e_2(\rho y)\) as before, so the phase is one for \(y\in\pp_D^j\). For \(x\in\pp_D^{m-w}\) and \(y\in\pp_D^j\) the polar character is also one by \(v_D(t\rho^2xy)\ge(g+1)/2-w\ge1-w\). Thus \(f_t\) is invariant under translations by \(\pp_D^j\) in \(L\). If \(j\le m-w\), this gives the first assertion.

For the second assertion, on a finite group with perfect polar form \(B\), expand two translation-invariant functions \(f,f'\) into characters. Their Fourier supports belong to \(U^\perp,(U')^\perp\) if their translation groups are \(U,U'\). If \(U^\perp\subset U'\), all characters in the two supports have mutually orthogonal frequency vectors. Completing the square gives \(G(Qff')G(Q)=G(Qf)G(Qf')\), since \(Q(a+b)=Q(a)Q(b)\) on pairs of these frequencies. Here the annihilator of the first translation group begins at grade \(m-w+(g+1)/2\) and lies in the second when \(g+g'\ge2w-2\). The identity \(f_tf_{t'}=f_{t+t'}\) proves the assertion on each line, including the reciprocal defining \(R_+\).

Finally the ratio of \(1+u/\beta\) for \(u,u'\) has its first differing grade \(g_-(u-u')\); the two analogous upper units differ at \(g_+(v-v')\). A finite such grade is odd, whereas the first nonzero principal-unit grade of a ground unit is divisible by four. Two points on one line give the same class exactly when that grade exceeds \(12e\). The two proved identities give identical prescribed values on each such fibre. Lower and upper endpoints themselves have distinct valuation classes modulo four. Relations within one fibre and the stated additive relations are thereby settled; general products of endpoints still require an argument.
\end{proof}

\subsection{Comparison as the scalar depth varies}

\begin{proposition}[Scalar comparison controlled by the wild different]\label{calcs:D1.5-204-34337}
Let \(D/F\) be totally ramified quartic with no quadratic intermediate field, and put \(w=v_D(\mathfrak D_{D/F})-3\). For every odd-Swan compact type with \(s>6w\), one irreducible induced parameter matches the determinant, absolute standard factor, and all scalar twists with \(|4\Sw\chi-s|>w\).
\end{proposition}
\begin{proof}
We construct \(Y=\Ind_{D/F}\theta\) over any finite extension
\(F/\mathbf Q_2\). The same parameter will also work for twists
of gap \(g=|4\Sw(\chi)-s|\ge\lceil2w/3\rceil\) on the branch where
\(g\not\equiv w\pmod4\). The two branches have distinct residue
classes \(s\) and \(-s\) modulo four.

\proofstep{1}{Conjugate differences}\hypertarget{proofstep:3263378}{}  Let \(E/F\) be the normal closure and \(T/F\) its maximal tame subfield. Wild inertia is the regular Klein four-group. Its three nonidentity elements are conjugate in the full group, so it has one ground break \(b=w/3\): the permutation augmentation has dimension three and has exactly this break. Put \(r=e(E/D)=e(T/F)\), an odd integer, and extend \(v_D\) to \(E\). The break over \(T\) is \(rb\) in the normalized \(E\)-valuation, by tame scaling and the single break. One has \(b<2e\). Indeed the three quadratic subfields of \(E/T\) have the same break and at least one Kummer square class has even valuation. It can be represented by a unit. For that quadratic the polynomial different of a square root of the unit has exponent \(2e_T\), so the field different has exponent at most \(2e_T\) and its break is at most \(2e_T-1\).

For a nonidentity wild element \(\sigma\) and \(z\in E^\times\), \(v_D(\sigma z/z-1)\ge b\), with equality if \(v_E(z)\) is odd. To verify this, expand a unit in a uniformizer of \(E\) with Teichm\"uller coefficients. Wild inertia fixes the coefficients, and the change of the unit has normalized \(E\)-valuation at least \(rb+1\). The quotient for a uniformizer power of odd exponent has leading valuation exactly \(rb\). In particular this equality applies to elements of \(D\) of odd \(D\)-valuation. For any \(x\in D\) write its conjugates as \(x+d_i\). The trace ideal gives \(v_D(\Tr x)\ge v_D(x)+w\). Expanding the second elementary function gives
\begin{equation*}
\fitmath{.987\linewidth}{e_2(x)=3x\Tr x-6x^2+e_2(d_1,d_2,d_3,d_4),
       \qquad v_D(e_2(x))\ge2v_D(x)+2b .}
\end{equation*}
Here \(v_D(6)=4e>2b\). Thus the two perturbations in the fixed-lattice formula are identically one whenever \(g\ge N:=\lceil4b\rceil\), since their arguments have valuation at least \(g+1-2w+2b=g+1-4b>0\) on \(L\).

\proofstep{2}{Values on the two unit lines}\hypertarget{proofstep:3265285}{}  The different exponent is even because the discriminant character is unramified and the discriminant square class therefore has even valuation. Thus \(w=2\ell+1\) is odd. Let \(U=\pp_D^{m-\ell}/\pp_D^m\) in \(L\); it is isotropic for \(B(x,y)=\psi_D(\beta xy)\), with \(U^\perp=\pp_D^{m-\ell-1}/\pp_D^m\). Fix \(x_0\) satisfying \(B(x_0,y)Q(y)=1\) for \(y\in U\), which exists by perfection. If \(g\ge(w+1)/2\), then \(f_t(x)=\psi_F(-t e_2(\rho x))\) is invariant under \(U^\perp\), where \(\rho=1\) or \(\beta\). Indeed at \(y\in U^\perp\) the improved bound gives \(v_D(t e_2(\rho y))\ge g-w+2b=g-b>0\), and the polar term with any \(x\in L\) has valuation at least \(1-w\) for the raw character. Summing first over cosets of \(U\) selects the single coset \(x_0+U^\perp\) for \(Q\). The two prescriptions therefore become
\begin{equation*}
\fitmath{.987\linewidth}{R_-(u)=\psi_F(-u e_2(x_0)),\qquad
 R_+(v)=\psi_F(v e_2(\beta x_0)).}
\end{equation*}
Each is an additive character on the indicated range of its line.

We use \(A_N=D^\times/(F^\times U_D^N)\). In this quotient prescribe the displayed values on the units \(1+u/\beta\) and \(1+v\beta\) for the grades in the theorem. All these grades are at least \(a=\lceil2b\rceil\ge(w+1)/2\), and \(2a\ge N\). Multiplication of the units consequently adds their increments modulo \(\pp_D^N\). The two lines have distinct odd valuation classes modulo four and the ground line has class zero. Their graded coordinates are independent after truncation, so the two additive characters define a character of the subgroup \(H\) generated by these units. Triviality from grade \(N\) gives independence of representatives. Every nonidentity element of \(H\) has a representative \(1+X\) of first odd grade \(a\le g<N\) with \(g\ne w\). Indeed on the branch of class \(w\bmod4\) only grades strictly above \(w\) were used.

\proofstep{3}{Compatibility with the absolute root}\hypertarget{proofstep:3267225}{}  The cyclic subgroup generated by \([\beta]\) in \(A_N\) has order divisible by eight and intersects \(H\) trivially. To prove this, suppose \([\beta^n]\in H\); its valuation forces \(4\mid n\). Fix a nonidentity wild \(\sigma\). The first grade of \(\sigma\beta/\beta-1\) is exactly \(b\). Squaring twice doubles this grade each time since \(2b<4e=v_D(2)\). If \(n/4\) is odd, the grade of \(\sigma\beta^n/\beta^n-1\) is exactly \(4b\). If \(8\mid n\), its grade is at least \(\min(8b,4b+4e)>5b\). Further integer powers cannot decrease the grade. For a nonidentity member of \(H\), removing a ground factor gives \(1+X\) of first grade \(g\); then the grade of its conjugate quotient is exactly \(g+b\) because \(v_E(X)\) is odd. It is strictly below \(5b\) and differs from \(4b\). This rules out such an intersection. If \([\beta^4]=1\), its conjugate quotient would instead have grade at least \(N+b>4b\). This proves the order assertion.

The untwisted value \(r_1=\lambda_{D/F}\mu_0(\beta)^{-1}G(Q)\) is an eighth root of unity by the finite quadratic-form argument above. Prescribe \(\alpha([\beta])=r_1\) and take the constructed character on \(H\). The trivial intersection makes the prescriptions compatible; extend to \(A_N\). With \(\theta=\Lambda_D\mu_0\alpha\), the exact stationary formulas give all the claimed signed factors. For the stated field-specific threshold, \(s>6w\) gives \(m\ge3w+1,\ k=m-w\ge2w+1\), and every upper test has \(h>3w/2\). These are the estimates used for both quadratic formulas, including the disappearance of all terms of degree at least three. Also \(N\le k\), so this correction leaves every stationary sum unchanged except at its endpoint. The raw ordinary law gives \(\Sw_D\theta=s-w\), and \(s/4>b\) gives irreducibility as above. The determinant follows from \(\mu_0|_{F^\times}=\Delta_{D/F}\). Thus the construction of this parameter needs no additional lower bound on \(s/e\).
\end{proof}

\begin{proposition}[Scalar compatibility across the fourth-power relation]\label{calcs:D1.5-204-41080}
For a totally ramified quartic field without a quadratic intermediate field and odd \(s>6w\), one parameter matches the determinant, untwisted standard factor, and all signed scalar factors satisfying
\[
 |4\Sw\chi-s|\ge\lceil2w/3\rceil.
\]
The lower and upper prescriptions are compatible on their intersection, including the fourth-power relation.
\end{proposition}
\begin{proof}
Put \(h=\Sw_F\chi\) and \(a=\lceil2w/3\rceil\). To include
grade \(w\) on either branch, for arbitrary residue degree, we must
check one additional relation.

\proofstep{1}{Possible relation on \(\beta^4\)}\hypertarget{proofstep:3270196}{}  Keep \(b=w/3,\ N=\lceil4b\rceil\), and generate \(H\subset A_N\) using both unit lines at all grades \(g\ge a\). Their additive prescriptions still give a character of \(H\) because \(2a\ge N\). The conjugate-quotient calculation above shows that no power \([\beta^{8n}]\) can be a nonidentity element of \(H\). If \([\beta^{4n}]\in H\) for odd \(n\), then \([\beta^4]\in H\) since \(A_N\) is a finite 2-group. Thus the only possible additional prescription is the value on \([\beta^4]\), in which event it has order two.

Write the coefficients of the minimal polynomial of \(\beta\) as \(1,-S_1,S_2,-S_3,P\) in descending order. Put \(A_0=S_1 S_3-P\). The identity
\begin{equation*}
\fitmath{.987\linewidth}{\frac{\beta^4}{A_0}
   =1+\frac{u}{\beta}+v\beta+\frac{S_1^2-S_2}{A_0}\beta^2,
 \qquad u=-\frac{P S_1}{A_0},\qquad v=\frac{S_3-S_1 S_2}{A_0}}
\end{equation*}
follows by eliminating \(\beta^3\) with the polynomial divided by \(\beta\). The trace ideal gives \(v_D(S_1/\beta)\ge w\) and \(v_D(S_3/\beta^3)\ge w\), the latter by \(S_3=P\Tr(\beta^{-1})\). Consequently \(v_D(A_0)=v_D(P)\), and both \(u/\beta,v\beta\) have grade at least \(w\). The four lines \(F,F/\beta,F\beta,F\beta^2\) have distinct valuation classes modulo four. It follows, even after allowing a ground factor, that \([\beta^4]\in H\) exactly when
\begin{equation}\label{eq:calculation-68}
\fitmath{.86\linewidth}{v_D(S_2/\beta^2)\ \ge\ N .}
\end{equation}
Indeed \(v_D((S_1/\beta)^2)\ge2w\ge N\), and under \eqref{eq:calculation-68} the first two increments give the product of the two prescribed units modulo \(U_D^N\).

\proofstep{2}{Trace identity for the two unit lines}\hypertarget{proofstep:3271847}{} Assume \eqref{eq:calculation-68}.  For every \(x\in\pp_D^{m-w}\),
\begin{equation}\label{eq:calculation-69}
\fitmath{.86\linewidth}{\psi_F(-u e_2(x)+v e_2(\beta x))=\psi_D(2\beta x^2).}
\end{equation}
Both sides are additive characters of this lattice. For the left side this follows from the polar formula for each line and the fact that both grades are at least \(w\). For the right side the cross term is \(4\beta xy\), of grade at least \(8e+1-2w\ge1-w\). It suffices to verify \eqref{eq:calculation-69} on \(x=t\beta^j\), \(t\in F,\ 0\le j\le3\), of grade at least \(m-w\). These four lines form a basis whose nonzero summands have distinct grades modulo four, so each summand meets the lattice bound.

Let \(y_i=\beta_i/\beta\) for the four conjugates and let \(A,B,C,P'\) be their four elementary symmetric functions. Write \(T_j=\sum_i y_i^j,\ E_j=e_2(y_1^j,\ldots,y_4^j)\). Here \(v_D(A),v_D(C)\ge w,\ v_D(B)\ge N\), and \(P'\equiv-1\bmod\pp_D^w\) by the polynomial evaluated at \(1\). The trace ideal gives \(v_D(T_j)\ge w\) for every \(j\ge0\). With \(\delta_i=y_i-1\) one has \(v_D(\delta_i)\ge b\) and \(e_2(\delta)=B-3A+6\equiv6\bmod\pp_D^w\). Expanding \(y_i^j-1=j\delta_i+O(\delta_i^2)\) in the normal closure shows
\begin{equation*}
\fitmath{.987\linewidth}{E_j=3T_j-6+e_2(y_1^j-1,\ldots,y_4^j-1)
                  \equiv6(j^2-1)\pmod{\pp_D^w},}
\end{equation*}
since every omitted product has grade at least \(3b=w\). Newton's identity gives \(T_3\equiv3C\bmod\pp_D^{2w}\). The quartic recurrence gives \(T_{i+4}\equiv T_i\bmod\pp_D^{2w}\) because \(A,B,C,P'+1\) and all the \(T_i\) have grade at least \(w\).

Put \(U_0=u/\beta,\ V_0=v\beta\). The formulas for \(u,v\) give \(U_0\equiv A,\ V_0\equiv C\bmod\pp_D^{2w}\). Upon dividing the difference of the arguments of \eqref{eq:calculation-69}, with the ground trace taken on the right, by \(t^2\beta^{2j+1}\), one obtains
\(-U_0 E_j+V_0 E_{j+1}-2T_{2j+1}.\)
This has grade at least \(2w\). For even \(j\), \(T_{2j+1}\equiv A\bmod\pp_D^{2w}\); for odd \(j\), it is congruent to \(3C\). The formula for \(E_j\) gives coefficients of \(A,C\) divisible by four in both parities, and \(v_D(4)=8e\ge w\). Restoring the factor of grade \(2v_D(x)-s\ge1-2w\) places the difference in \(\pp_D\cap F=\pp_F\). This proves \eqref{eq:calculation-69}.

\proofstep{3}{The discriminant and the fourth power of the Gauss sum}\hypertarget{proofstep:3274273}{}  Write \(f=[k_F:\mathbf F_2]\). Under \eqref{eq:calculation-68},
\begin{equation}\label{eq:calculation-70}
\fitmath{.86\linewidth}{\Delta_{D/F}(\varpi_F)=(-1)^f .}
\end{equation}
Indeed the primitive permutation group of the normal closure is \(A_4\) or \(S_4\), with wild subgroup \(V_4\). If tame inertia has order three, Frobenius acts on its image \(C_3\) in \(G/V_4\subset S_3\) by the \(2^f\)-power map. Its sign on the four embeddings is precisely the sign of this action, proving \eqref{eq:calculation-70}. If tame inertia is trivial, \(G/V_4\) is cyclic and acts transitively on the three nonidentity wild elements. Thus \(G=A_4\), the sign is trivial, and the residue extension has degree three. The four leading residues of \(\sigma\beta/\beta-1\), including zero and taken at grade \(b\), form a two-dimensional additive \(\mathbf F_2\)-subspace of \(k_E\). The wild group acts trivially on the associated graded and every nonidentity element gives a nonzero residue, which proves additivity and injectivity. Their second elementary function is zero: \(e_2(\delta)=B-3A+6\) has grade strictly greater than \(2b\), by \eqref{eq:calculation-68}, \(w=3b\) and \(4e>2b\). After any identification of the grade with \(k_E\), the polynomial of this subspace is therefore \(X^4+dX\) with \(d\ne0\). Ratios of its distinct nonzero roots give nontrivial cube roots of unity in \(k_E\). Hence \(3f\) is even, which proves \eqref{eq:calculation-70} in this case as well.

Let \(U,x_0\) be the isotropic subgroup and its selected translate from the preceding proof. The refinement \(Q_0=Q B(x_0,\cdot)\) is trivial on \(U\). Summing over \(U\) reduces \(G(Q_0)\) to the normalized Gauss sum of a nonsingular refinement on the elementary group \(U^\perp/U\) of \(\mathbf F_2\)-dimension \(f\). Splitting its polar form into nonalternating lines and alternating planes gives \(G(Q_0)^4=(-1)^f\). Translation gives \(G(Q)=G(Q_0)Q(x_0)\). As \(4L=0\), \(Q(x_0)^4=B(x_0,x_0)^{-6}=B(x_0,x_0)^2\). Since \(\lambda_{D/F}^4=1\) and \(\mu_0(\beta)^{-4}=\Delta_{D/F}(\varpi_F)\), equations \eqref{eq:calculation-69} and \eqref{eq:calculation-70} give exactly
\begin{equation*}
\fitmath{.987\linewidth}{r_1^4=\psi_D(2\beta x_0^2)
       =\psi_F(-u e_2(x_0)+v e_2(\beta x_0))=R_-(u)R_+(v).}
\end{equation*}
This is the required value on \([\beta^4]\). If \eqref{eq:calculation-68} fails, the two subgroups have trivial intersection by the first paragraph. In either event their prescriptions extend to one character of \(A_N\), proving the simultaneous comparison.
\end{proof}

\begin{proposition}[Complete scalar comparison under the field norm bound]\label{calcs:D1.5-533-0}
Suppose \(D/F\) has no quadratic intermediate field, \(s>6w\) is odd, \(m=(s+1)/2\), and \(\ell=(w-1)/2\). If
\begin{equation}\label{eq:calculation-71}
\fitmath{.86\linewidth}{\begin{aligned}
 v_D(e_2(z))&\ge 2v_D(z)+w\qquad(z\in D^\times),\\
 \Lambda_D(1+x)&=\psi_D(\beta x)\qquad(x\in\pp_D^{m-\ell}),
 \end{aligned}}
\end{equation}
then an unramified correction gives an irreducible parameter with the prescribed determinant and every signed scalar factor. The assertion extends to the full scalar-twist orbit. For the original odd-Swan pair, the rank-two comparisons hold at \(t<s/6\) and \(t>3s/8\).
\end{proposition}
\begin{proof}
To prove this, the second condition says \(Q|_U=1\). For either scalar line put \(\rho=1\) or \(\beta,\ g=v_D(t\rho^2/\beta)>0\). At every \(y\in U^\perp\) the first condition gives
\(v_D(t e_2(\rho y))\ \ge\ -s+g+2(m-\ell-1)+w=g>0 .\)
Thus \(f_t=\psi_F(-t e_2(\rho\cdot))\) is trivial on \(U^\perp\). Both \(Q\) and \(Qf_t\) are trivial on \(U\); their polar forms have the same annihilator \(U^\perp\) of \(U\), since their coefficients differ by a unit of \(D\). Summing over cosets of \(U\) reduces both normalized Gauss sums to the same form on \(U^\perp/U\). Consequently \(R_-(u)=R_+(v)=1\) for every scalar test. Also \(v_D(S_2/\beta^2)\ge w>2w/3\). The discriminant argument for \eqref{eq:calculation-70} only requires \(e_2(\delta)\) of grade strictly above \(2b\), which follows here from \(w=3b\), the trace bound and \(4e>2b\). Thus \(\Delta_{D/F}(\varpi_F)=(-1)^f\). The fourth power of \(G(Q)\) is \((-1)^f\), whence \(r_1^4=1\). The valuation class of \(\beta\) generates \(D^\times/(F^\times\OO_D^\times)\) of order four. Choose its character \(\alpha\) taking value \(r_1\) on \(\beta\). The unramified correction \(\mu_0\alpha\) has the required determinant and all the prescribed endpoints.

\proofstep{1}{Field criterion from conjugate differences}\hypertarget{proofstep:3279242}{}  For the first condition of \eqref{eq:calculation-71}, fix any \(\gamma\in D\) of odd valuation. It suffices that \(w\le4e\) and \(v_D(e_2(\gamma)/\gamma^2)\ge w\); these conditions are also necessary by taking \(z=1,\gamma\) in \eqref{eq:calculation-71}. To see sufficiency put \(\delta_i=\gamma_i/\gamma-1\), of grades at least \(b=w/3\). The trace ideal and \(v_D(6)=4e\) give \(v_D(e_2(\delta_i))\ge w\) from \(e_2(\delta_i)=e_2(\gamma)/\gamma^2-3\Tr(\gamma)/\gamma+6\). Expand \(z=\sum_{j=0}^3 a_j\gamma^j\) in the valuation basis. Each term has grade at least \(v_D(z)\), and
\begin{equation*}
\fitmath{.987\linewidth}{z_i-z=H\delta_i+O(\pp_E^{\,r(v_D(z)+2b)}),\qquad
                  H=\sum_{j=0}^3 j a_j\gamma^j,\quad r=e(E/D).}
\end{equation*}
Consequently \(e_2(z_1-z,\ldots,z_4-z)\) agrees with \(H^2e_2(\delta_i)\) up to grade \(2v_D(z)+3b\). The identity \(e_2(z)=3z\Tr z-6z^2+e_2(z_i-z)\) now gives the first inequality of \eqref{eq:calculation-71} on all of \(D\).

These hypotheses hold on families of unbounded conductor and wild different. For example let \(D=F(\gamma)\) with Eisenstein polynomial \(X^4+aX+\varpi_F\), where \(n=v_F(a)\) satisfies \(1\le n\le e\) and \(3\nmid n\). The resolvent on partitions of its four roots into two pairs is \(Z^3-4\varpi_F Z-a^2\). Its Newton polygon has one slope \(-2n/3\), since \(2e+1>4n/3\); its roots have nonintegral valuation, so it has no ground root. A quadratic intermediate would preserve such a partition, proving that these fields have none. The derivative at \(\gamma\) has valuation \(4n\), giving \(w=4n-3\le4e\), and \(e_2(\gamma)=0\). The field condition thus holds for every \(z\), independently of the coefficient of the type. For every odd \(s>6w\) and every \(\beta\) of valuation \(-s\), labels meeting the second condition exist: the displayed ordinary law is already a character on \(U_D^{m-\ell}\) since \(v_D(\beta)+2(m-\ell)=2-w\), and it extends to \(D^\times\) and the odd compact type. This proves a forward scalar theorem for all such labels and coefficients. Other labels on the same fields still enter the general character problem.

Twisting both members of the constructed pair reindexes the
scalar tests by multiplication. For the original pair use the
lower argument in the proof of Lemma~\ref{calcs:D1.5-204-21984}
with the unramified correction. Above \(3s/8\), vary the scalar
coefficient at the first integral height strictly exceeding
\(3s/8\). The units at that height span the corresponding
additive ideal, so the scalar identity gives the congruence of
Lemma~\ref{calcs:D1.4}, proving the upper comparison.
\end{proof}

\subsection{Translations and independence of the presentation}

\begin{lemma}[Translation formulas for the residual scalar values]\label{calcs:D1.5-533-4000}
For every quartic defining field without a quadratic intermediate field and odd \(s>6w\), each individual scalar prescription, including the innermost grades, can be evaluated by translation on the common midpoint quotient. This evaluates the remaining relations but does not assume that their prescribed values extend to a character.
\end{lemma}
\begin{proof}
We use the common subgroup \(U\subset L\) and its
annihilator \(P_1=U^\perp\), also for \(0<g<(w+1)/2\).
Write \(f_t(x)=\psi_F(-t e_2(\rho x))\), \(d_t=t\rho^2/\beta\), where \(\rho=1\) or \(\beta\). Its polar form is \(B(d_t x,y)\), where \(B(x,y)=\psi_D(\beta xy)\), and \(g=v_D(d_t)>0\). Fix \(a\in L\) for which \(Q B(a,\cdot)\) is trivial on \(U\).

The restriction \(f_t|_{P_1}\) is an additive character for every such \(g\): on two arguments of grade at least \(m-(w+1)/2\), the polar coefficient has grade at least \(g-w\ge1-w\). By perfection there is a unique \(h_t\in L/U\) with \(B(h_t,y)=f_t(y)\) on \(P_1\). It depends additively on \(t\) on each line. With any lift to \(L\), put \(v_t=(a-h_t)/(1+d_t)\). Then
\begin{equation}\label{eq:calculation-72}
\fitmath{.86\linewidth}{\frac{G(Qf_t)}{G(Q)}
                     =\frac{(Qf_t)(v_t)}{Q(a)}.}
\end{equation}
This gives \(R_-\) directly and \(R_+\) by inversion. Indeed the two refinements \((Qf_t)B((1+d_t)v_t,\cdot)\) and \(Q B(a,\cdot)\) coincide on \(P_1\), are trivial on \(U\), and have the same annihilator \(P_1\) of \(U\) for their polar forms. Their normalized sums both reduce to the common refinement on \(P_1/U\). Applying the Gauss translation identity to each gives \eqref{eq:calculation-72}. Changing the lift of \(h_t\) changes \(v_t\) by an element of \(U\) and preserves the value in \eqref{eq:calculation-72}.

There is a uniform bound on the part of \(h_t\) to determine. Put
\begin{equation*}
\fitmath{.987\linewidth}{c_D=\min\{w,4e,v_D(e_2(\beta)/\beta^2)\},\qquad
      j=m-(w+1)/2,\qquad
      r_t=\max\{0,\lfloor(w-c_D-g)/2\rfloor+1\}.}
\end{equation*}
The preceding valuation-basis argument, with \(c_D\) in place of \(w\), gives \(v_D(e_2(z))\ge 2v_D(z)+c_D\) for every \(z\in D^\times\). This is intrinsic: after capping the infimum of \(v_D(e_2(z))-2v_D(z)\) over \(z\ne0\) at \(w\), evaluating at \(1,\beta\) gives the reverse inequality. On \(\pp_D^{j+r_t}\) the argument of \(f_t\) has strictly positive valuation. Its dual point therefore lies in \(\pp_D^{m-\ell-r_t}/\pp_D^{m-\ell}\). In particular \(h_t=0\) whenever \(g>w-c_D\), and always \(c_D\ge2w/3\). The point can be obtained by ordinary trace duality on the indicated quotient.

Equation \eqref{eq:calculation-72} evaluates each individual sign for arbitrary source labels. The remaining assertion is simultaneous multiplicativity: for products of endpoints equal to a ground element modulo \(U_D^N\), the corresponding products of these evaluations (with the inversions on the upper line and the standard-root factor on the lower line) must equal one. The half-different theorem proves this for the subgroup it treats. In the inner range \(2g<w\), products of odd increments can contribute even coordinates before grade \(w\); the fourth-power trace comparison above uses \(v_D(S_2/\beta^2)\ge w\) when it is needed. Formula \eqref{eq:calculation-72} gives the values in the remaining relation without assuming that they extend to a character.
\end{proof}

\begin{lemma}[Dependence of scalar relations on the field label]\label{calcs:D1.5-533-7154}
At a fixed quartic coefficient, the variation of any product of scalar prescriptions under a change of field-unit label is given by one differential trace expression. Vanishing of this expression and validity of the relation for a reference refinement are separate conditions; neither is asserted here for arbitrary defining fields.
\end{lemma}
\begin{proof}
Fix \(D,\beta,s\) as above, and change the refinement from \(Q\) to \(Q B(a,\cdot)\), \(a\in L\). All such changes are realized: on \(U_D^{m-w}/U_D^m\) multiply the old field label by the inverse of \(B(a,\cdot)\) and extend to \(D^\times\). Only the refinement enters the scalar discrepancies. For a scalar coefficient \(c\), including \(c=0\), put \(t_c=\beta/(\beta+c)\), an integral element of \(D\). Denote the discrepancy for the initial unramified correction by \(r(c;Q)\). Then
\begin{equation}\label{eq:calculation-73}
\fitmath{.86\linewidth}{\frac{r(c;Q B(a,\cdot))}{r(c;Q)}
                    =Q(t_c a)^{-1}\psi_F\big(c e_2(t_c a)\big).}
\end{equation}
Below the quartic depth this is direct translation of \(G(Qf_c)\); it includes the untwisted factor. Above the quartic depth the ratio is \((Qf_{1/c})((1-t_c)a)/Q(a)\), where the deformation uses \(\rho=\beta\). Expand \(Q(a)\) on \((1-t_c)a+t_c a\) and use \(\beta(1-t_c)=c t_c\). The difference from \eqref{eq:calculation-73} is the phase \(\psi_F(-c(\Tr(t_c a))^2)\), which equals one. Indeed \(v_D(t_c)=g=4h-s\), the trace has grade at least \(m+g\), and the argument has grade at least \(1+g\).

For integers \(n_c\) of finite support put \(\Phi(X)=\prod_c(X+c)^{n_c}\). A relation among endpoints in \(A_N\) means \(\Phi(\beta)\in F^\times U_D^N\). Every such relation satisfies
\begin{equation}\label{eq:calculation-74}
\fitmath{.86\linewidth}{T=\sum_c n_c t_c
                      =\beta\,\frac{\Phi'(\beta)}{\Phi(\beta)}
                          \ \in\ \pp_D^w .}
\end{equation}
Here is a proof using the single break \(b=w/3\). In the normal closure let \(\delta_i=\beta_i/\beta-1\) be the three nonzero conjugate differences. They and their pairwise differences all have grade exactly \(b\), by the wild action on the four embeddings. Expand
\begin{equation*}
\fitmath{.987\linewidth}{H(X)=\frac{\Phi(\beta(1+X))/\Phi(\beta)-1}{X}.}
\end{equation*}
All coefficients are integral, including for negative \(n_c\), by expansion of \(\prod(1+t_c X)^{n_c}\). The conjugate quotient of an element of \(F^\times U_D^N\) differs from one by grade at least \(N+b\). Thus \(v_D(H(\delta_i))\ge N\). Interpolate \(H\) at the three \(\delta_i\) and evaluate at zero. The three Lagrange coefficients are units because each numerator and denominator is a product of two quantities of grade \(b\). The remainder at zero has grade at least \(3b\): its factor is \(\prod(-\delta_i)\), and the third divided difference of an integral power series at these positive-grade points and zero is integral. For monomials this divided difference is a complete homogeneous symmetric polynomial, and the series converges. It follows that \(H(0)=T\) has grade at least \(w\).

Consequently for any fixed endpoint relation, the variation of its product of prescribed signs is an additive character of \(a\), independent of the initial refinement. More explicitly put
\begin{equation*}
\fitmath{.987\linewidth}{E=[X^2]\prod_c(1+t_c X)^{n_c}.}
\end{equation*}
The multiplicative quadratic law gives
\begin{equation}\label{eq:calculation-75}
\fitmath{.86\linewidth}{\prod_c\left(\frac{r(c;Q B(a,\cdot))}{r(c;Q)}\right)^{n_c}
    =\psi_F\!\left(\Tr(\beta a^2 E)
                       +\sum_c n_c c\,e_2(t_c a)\right).}
\end{equation}
Indeed \(Q(Ta)=1\) by \eqref{eq:calculation-74}, since \(v_D(a)\ge m-w\). The remaining cross terms in expanding \(Q(Ta)\) give exactly \(E\), including \(\binom{n_c}{2}t_c^2\) for every integer multiplicity. To see additivity, the polar of the single factor \eqref{eq:calculation-73}, at \(a,a'\), is \(\psi_D(-\beta t_c aa')\). The trace-product term in polarizing \(c e_2(t_ca)\) has trivial phase: below the source depth its grade is at least \(s-4h+1\), and above it the preceding trace bound applies. Taking the product gives \(\psi_D(-\beta T aa')=1\) by \eqref{eq:calculation-74}. Thus \eqref{eq:calculation-75} reduces the label dependence of every possible relation to an explicit additive sign.

For clarity, if \(\beta_i,a_i\) denote conjugates, its off-diagonal coefficient multiplying \(a_i a_j\) is
\begin{equation*}
\fitmath{.987\linewidth}{\beta_i\beta_j\,
        \frac{\,\beta_i\Phi'(\beta_i)/\Phi(\beta_i)
               -\beta_j\Phi'(\beta_j)/\Phi(\beta_j)\,}{\beta_i-\beta_j}.}
\end{equation*}
This follows by subtracting \(x/(x+c)\) at two conjugates. Thus
there are two separate questions. Does \eqref{eq:calculation-75}
vanish additively for every relation, and do the prescribed values
satisfy the relations for one refinement? The first question reduces
to \(a=t\beta^j\) with \(t\in F,\ 0\le j\le3\), because the four
valuations are distinct modulo four. For the second question
\eqref{eq:calculation-71} supplies a sufficient condition.
\end{proof}

\begin{proposition}[Independence of scalar relations from the field label]\label{calcs:D1.5-533-11986}
For a quartic defining field without a quadratic intermediate field and odd \(s>6w\), every relation among the scalar endpoints has the same product of prescribed signs for every compact field label at the fixed coefficient. If \(v_D(e_2(z))\ge2v_D(z)+w\) for all \(z\ne0\), every label therefore admits an irreducible parameter with the prescribed determinant and all signed scalar factors.
\end{proposition}
\begin{proof}
Fix a relation among the scalar endpoints in \(A_N\) at the
coefficient \(\beta\). Independence of the compact field label will
allow us to apply the field recognition criterion and its trinomial
special case after checking the relations for a single label.

We prove that the additive phase in \eqref{eq:calculation-75} always equals one. Write \(p\) for the minimal polynomial of \(\beta\), and \(p^{[2]}\) for its second Hasse derivative (the coefficient of \(Z^2\) in \(p(X+Z)\)). Keep \(T=\beta\Phi'(\beta)/\Phi(\beta)\), and in this proof write \(E_2=[X^2]\prod_c(1+t_c X)^{n_c}\). The same interpolation at the three nonzero conjugate differences now gives the stronger congruence
\begin{equation}\label{eq:calculation-76}
\fitmath{.86\linewidth}{E_2\equiv \beta\frac{p^{[2]}(\beta)}{p'(\beta)}T
                                    \pmod{\pp_D^w}.}
\end{equation}
Indeed put \(P(X)=\prod_{i=1}^3(X-\delta_i)\) and let \(I(X)\) be the polynomial of degree at most two interpolating \(H\) there, with \(H\) as in \eqref{eq:calculation-74}. The bounds on the Lagrange polynomials give \(v_D(I(0))\ge N,\ v_D(I'(0))\ge N-b\ge w\). Write \(H=I+PK\); \(K(0),K'(0)\) are integral by the integral divided-difference formula, also with a repeated zero for the derivative. Equivalently this follows by division of the integral power series by the monic polynomial \(P\) with all nonleading coefficients of positive valuation. Now \(v_D(P(0))=3b=w\) and \(v_D(P'(0))\ge2b\). Since \(T=H(0)\), replacing \(K(0)\) by \(T/P(0)\) in \(P'(0)K(0)\) incurs error of grade at least \(2b+N-w\ge w\). The term \(P(0)K'(0)\) has grade at least \(w\). As \(E_2=H'(0)\), this proves \eqref{eq:calculation-76} using \(P(0)=p'(\beta)/\beta^3,\ P'(0)=p^{[2]}(\beta)/\beta^2\).

Replacing \(E_2\) by \eqref{eq:calculation-76} inside \(\Tr(\beta a^2 E_2)\) changes the ground expression by grade at least \(-s+2(m-w)+w+w=1\), by the trace ideal. For conjugates indexed by \(i\), set \(X_i=\beta_i a_i\) and \(T_i=\beta_i\Phi'(\beta_i)/\Phi(\beta_i)\). We use
\begin{equation*}
\fitmath{.987\linewidth}{\frac{p^{[2]}(\beta_i)}{p'(\beta_i)}
                     =\sum_{j\ne i}\frac1{\beta_i-\beta_j}.}
\end{equation*}
Combining the resulting diagonal trace with the off-diagonal coefficient from \eqref{eq:calculation-75}, the entire argument there is congruent modulo \(\pp_F\) to
\begin{equation}\label{calc:10}
\fitmath{.86\linewidth}{\sum_{i<j}
                (X_i+X_j)\,\frac{X_iT_i-X_jT_j}{\beta_i-\beta_j}.}
\end{equation}
Indeed the off-diagonal numerator is \(X_iX_j(T_i-T_j)\),
and the two diagonal terms contribute \(X_i^2T_i-X_j^2T_j\).
Thus the divided difference is symmetric and the two terms of
\(X_i+X_j\) allow us to sum over ordered pairs without dividing by two.

By additivity in \eqref{eq:calculation-75}, take \(a=t\beta^j,\ t\in F,\ 0\le j\le3\), of grade at least \(m-w\); the valuation basis decomposes every admissible \(a\) into such terms. Set \(l=j+1\), and expand \(T=\sum_{h=0}^3 A_h\beta^h\). Equation \eqref{eq:calculation-74} and the distinct valuation classes give \(v_D(A_h\beta^h)\ge w\) term by term. Write \(S_i=\Tr(\beta^i)\), including \(S_0=4\). The contribution to \eqref{calc:10} from \(A_h\), divided by \(t^2 A_h\), is
\begin{equation*}
\fitmath{.987\linewidth}{\sum_{\nu=0}^{l+h-1}
          \big(S_{2l+h-1-\nu} S_\nu-S_{2l+h-1}\big).}
\end{equation*}
This follows by expanding the divided difference of \(X^{l+h}\) and using the factor \(\beta_i^l+\beta_j^l\) to sum over the two orderings of each pair. For every \(n\ge0\) the trace ideal gives \(v_D(S_n)\ge n v_D(\beta)+w\). On restoring the multiplier, every displayed summand therefore has grade at least
\begin{equation*}
\fitmath{.987\linewidth}{(2v_D(a)-s)+v_D(A_h\beta^h)+w
                   \ \ge\ 1-2w+w+w=1 .}
\end{equation*}
This proves that \eqref{calc:10} and hence \eqref{eq:calculation-75} have trivial additive phase. The result treats all integer multiplicities, both scalar branches and the standard root simultaneously.

For the stated consequence, choose one label ordinary on \(U_D^{m-\ell}\); its existence and its complete comparison under the trace inequality were proved above. Every other label at \(\beta\) changes \(Q\) by \(B(a,\cdot)\), by perfection. Its endpoint signs satisfy the same relations. They thus define a character on their subgroup of \(A_N\), which extends to \(A_N\), giving one parameter for all scalar twists of the given type. This correction can depend on the label. As in the proof of Proposition~\ref{calcs:D1.5-533-0},
all rank-two factors at \(t<s/6\) and \(t>3s/8\) agree for the
same parameter, since \(N\le2w+1\). For \(s>24e-4\) as well as \(s>6w\), every primitive rank-two test, including all scalar translates, agrees by the lower comparison and the two-scalar factorization: its twist-minimal core has depth at most \(3e-\tfrac12<s/6\), and any upper scalar has height \(>s/4>2(3e-\tfrac12)\).
\end{proof}

\begin{proposition}[The scalar interval controlled by the second norm coefficient]\label{calcs:D1.5-533-17114}
For the preceding quartic family, put
\[
 c_D=\min\{w,4e,v_D(e_2(\beta)/\beta^2)\}\ge2w/3.
\]
One parameter matches the determinant, standard factor, and every signed scalar twist with \(|4\Sw\chi-s|>w-c_D\). In particular every gap greater than \(w/3\) is covered.
\end{proposition}
\begin{proof}
The valuation-basis argument above shows that \(c_D\) depends only
on \(D/F\). When \(c_D=w\), the stated range includes all twists
because \(s\) is odd.

It suffices by label independence to use a label ordinary on \(U_D^{m-\ell}\), so \(Q|_U=1\). When \(g>w-c_D\), the valuation estimate gives \(f_t|_{U^\perp}=1\). Summing over \(U\) gives \(G(Qf_t)=G(Q)\), and the prescribed unit values on both lines are all one. The untwisted requirement is \(r_1\), with \(r_1^4=\Delta_{D/F}(\varpi_F)(-1)^f\).

If this fourth power is one, an unramified character trivial on \(F^\times\) takes the required value on \(\beta\) and is trivial on all the units. In the other case tame inertia must be trivial, the normal closure group must be \(A_4\), and \(f\) must be odd, by the discriminant proof above. Here \(b=w/3\) is an odd integer and \(v_D(e_2(\beta)/\beta^2)=2b\): the grade cannot exceed \(2b\), since then the leading two-dimensional additive group of conjugate differences would be a scalar \(\mathbf F_4\)-line in the residue extension of odd degree \(3f\). Thus \(c_D=2b\) and the claimed range is \(g>b\). Work temporarily modulo \(F^\times U_D^{2b+1}\). The units of the two lines at these grades multiply by adding their odd increments, because all products of two increments have grade \(>2b\). The quartic polynomial identity for \(\beta^4/A_0\) has first grade exactly \(2b\) on the \(F\beta^2\) coordinate; its other increments have grade at least \(w>2b\). This nonzero even grade is \(2\bmod4\), so it cannot be removed by a ground factor and \([\beta^4]\) is outside the subgroup of the prescribed units. Its square is one in this quotient. The class of \(\beta\) therefore has order eight and its subgroup intersects the prescribed units trivially. Choose the character taking \(r_1\) on \(\beta\) and one on these units, and pull it back to \(A_N\).

This establishes all relations among this subset of endpoints for the chosen label. The label-independence theorem transfers them to every label at the same coefficient. Extending the resulting character on their subgroup gives the one parameter in the statement. For \(c_D<w\), the outstanding scalar input is now confined to one reference label per coefficient and \(0<|4h-s|\le w-c_D\); relations with the previously prescribed endpoints are included. The finite scalar formulas reduce it to \(6w<s\le6w+8\), as follows. If \(s'=s-8>6w\), put \(\beta'=\pi^2\beta\), \(m'=(s'+1)/2\), and prescribe
\[
 \Lambda'(1+x)=\Lambda(1+\pi x)\psi_D((\pi^2-\pi)\beta x),
 \qquad v_D(x)\ge m'-w.
\]
To verify multiplicativity put \(k'=m'-w\). For \(x,y\in\pp_D^{k'}\)
the quotient of the two old arguments multiplied together by the
argument at \(x+y+xy\) inverted is
\[
 1+\frac{(\pi^2-\pi)xy}{1+\pi(x+y+xy)}.
\]
Its increment has grade at least \(4+2k'\ge m\). The ordinary
law cancels the linear phase after removal of the denominator,
whose error has grade at least \(8+3k'-s=m'+1-3w\ge1-w\).
Extend the character to \(D^\times\). It is ordinary at \(\beta'\)
on \(U_D^{m'}\) and \(Q'(x)=Q(\pi x)\).

For \(c'=\pi^2c\), multiplication by \(\pi\) identifies the two
midpoint quotients. The lower deformation satisfies
\(c'e_2(x)=c e_2(\pi x)\), and on the upper line
\[
 (c')^{-1}e_2(\beta'x)=c^{-1}e_2(\beta\pi x).
\]
Thus Lemma~\ref{calcs:D1.5-204-29786} preserves both prescriptions.
The zero endpoint is unchanged because \(\mu_0(\pi^2)=\Delta_D(\pi)^2=1\).
Also \([\beta'+c']=[\beta+c]\) in \(A_N\). Every positive height
for \(s'\) comes from a height larger by two for \(s\). The omitted
heights one and two for \(s\) give only the standard endpoint,
since \(s-8>N\) and the deformations are trivial. This proves
equivalence of the two systems. Iterating gives the stated interval.
\end{proof}

\begin{proposition}[All scalar twists for quartic fields without a quadratic subfield]\label{calcs:D1.5-533-34574}
Let \(D/F\) be totally ramified quartic with no quadratic
intermediate field and put \(w=v_D(\mathfrak D_{D/F})-3\).
Every compact type \(\Pi\) of odd minimum Swan conductor \(s>6w\)
admits an irreducible parameter \(Y=\Ind_{W_D}^{W_F}\theta\) with
\(\det Y=\omega_\Pi\) such that
\[
 \gamma_F(z,Y\otimes\chi,\psi_F)
 =\gamma_F(z,\Pi\otimes(\chi\circ\det),\psi_F)
\]
for every smooth character \(\chi\) of \(F^\times\), including
the trivial character. Rank-two comparisons follow below depth
\(s/6\) and above \(3s/8\). If also \(s\ge24e-7\), they include
every primitive test and all its scalar translates.
\end{proposition}
\begin{proof}
\proofstep{1}{Exact scalar relations and the sharper kernel}\hypertarget{proofstep:3302263}{} 
Apply Proposition~\ref{calcs:D1.55} at the given coefficient.
Its proof checks exact relations on \(D^\times\), including the
ground factors. It uses the scalar formulas, the change of refinement
in \eqref{eq:calculation-73}--\eqref{calc:10}, and the algebraic trace
forms. It requires neither the present sharpening nor any rank-two
comparison for the quartic. In particular it supplies the reference
values even in the interval left open by
Proposition~\ref{calcs:D1.5-533-17114}.

Put \(b=w/3,\ N=\lceil4b\rceil\). The correction \(\mu_D\)
of \eqref{calc:107a} is already trivial on \(U_D^{2w+1}\).
We prove that it kills \(U_D^N\) by descending through the grades
from \(2w\) to \(N\). For \(y=t\rho^2/\beta\) of positive grade,
\(\rho=1\) or \(\beta\), the value on \(1+y\) is the ratio of
Lemma~\ref{calcs:D1.5-204-29786} or its reciprocal. In the range
of grades needed here the lower coefficients have positive height,
since \(2w<s\). For \(x\in\pp_D^{m-w}\),
\[
 v_D(t e_2(\rho x))\ge -s+v_D(y)+2(m-w)+2b=v_D(y)+1-4b .
\]
In particular a displacement of \(y\) along its line by \(z\)
of grade \(>4b-1\) leaves the function \(f_t\) unchanged on
the whole quotient. This applies on both lines, including a
displacement to zero.

The two lines realize all odd grades and every leading residue.
At an odd grade at least \(N\) the value is one by the displayed
estimate. At grades divisible by four use ground units, since
\(\Delta_D\) is unramified. For \(n\equiv2\bmod4,\ n\ge N\),
one has \(n>4b\), as \(3b\) is integral. Choose \(y,z\) of grades
\(1,n-1\) on the same line. Then
\[
 \mu_D(1+z)=1,\qquad \mu_D(1+y+z)=\mu_D(1+y).
\]
Hence the unit
\[
 \frac{(1+y)(1+z)}{1+y+z}=1+\frac{yz}{1+y+z}
\]
has value one and realizes every nonzero residue at grade \(n\)
by varying \(z\). This includes \(n=2\), even if \(y+z=0\).
This proves the desired kernel. Consequently \(\mu_D\mu_0^{-1}\)
factors through \(A_N\), since both corrections restrict to
\(\Delta_D\). Also \(N\le m-w\), so all scalar refinements are
preserved.

The determinant, irreducibility and fixed-coefficient inverse
are supplied by Proposition~\ref{calcs:D1.55}. The outer rank-two
comparisons now apply. For the assertion about primitive tests use
Proposition~\ref{calcs:D1.7} below, whose proof uses only the scalar
conclusion here. In fact \(s\ge18e-3\) suffices, and
\(24e-7\ge18e-3\).
\end{proof}

\section{Unramified tests and the transition to ramified tests}\label{sec:group-D1.5}\runningguide{Part \thepart\quad\S\thesection\qquad Unramified tests and the transition to ramified tests}

We first vary the scalar translate while the two leading characters
remain separated. This isolates the quadratic form whose Weil
index enters the ramified comparison.

\subsection{Separated tests and scalar translates}

\begin{proposition}[All unramified quadratic induction tests]\label{calcs:D1.5}
Suppose that the compact and induced presentations have a common
ordinary coefficient \(\beta\) in a quartic defining field without
a quadratic intermediate field, with odd \(s>6w\). If all signed
scalar factors match, every test induced from a character \(\xi\) of the unramified quadratic extension has matching signed factors and trivial Euler factors. The common Artin conductor is \(8+8\max(s/4,\Sw\xi)\).
\end{proposition}
\begin{proof}
Keep \(D/F,\beta,s>6w,\Lambda,\theta\) from the full scalar theorem.
We spell out why the bounded correction is determined even if one
starts with the two ordinary presentations at this common coefficient
and knows only the scalar comparisons. Apply the fixed-coefficient
inverse of \eqref{calc:107a} to \(\theta\), obtaining a compact
field label \(\Lambda'\). The two compact presentations at
\(\beta\) now have identical scalar factors.
The compact endpoint formulas show that \(\Lambda'/\Lambda\)
kills \(\beta\) and every \(\beta+t\) of positive scalar height:
choose any scalar with ordinary coefficient \(t\), extending
its ordinary character from the strict half-depth group.
All other terms of the compact formulas are identical, including
the upper scalar reference. For \(v_F t\ge0\) use
\(1+t/\beta\in U_D^m\). For arbitrarily negative \(v_Ft\)
use \(1+\beta/t\in U_D^m\), so the quotient also kills every
such \(t\), hence \(F^\times\). Generation by
\eqref{calc:107p}--\eqref{calc:107q} proves
\(\Lambda'=\Lambda\). In particular the kernel improvement
of the full scalar theorem applies to this same pair. This
argument compares labels at a fixed coefficient and makes no
identification of unrelated embeddings by scalar tests.

Let \(K/F\) be the unramified quadratic extension, \(D'=DK\), and put \(\psi_K=\psi_F\Tr_{K/F}\). For the compact type over \(K\) take the same coefficient \(\beta\) and the label
\(\widetilde\Lambda(u)=(-1)^{v_{D'}u}\Lambda(N_{D'/D}u).\)
Then the unique corrected inducing character at that coefficient over \(K\) is \(\theta\circ N_{D'/D}\).

The base-changed quartic \(D'/K\) is totally ramified
with the same wild different \(w\). On \(U_{D'}^m\) the norm
cross term has grade at least \(2m=s+1\), so the displayed compact
label is ordinary at \(\beta\). Write
\(\Tr'x=x+x^\sigma\) and \(N'x=xx^\sigma\).
For every field label, its refinement on grade \(m-w\) satisfies
\begin{equation}\label{calc:17}
\fitmath{.86\linewidth}{Q_K(x)=Q(\Tr'x)\psi_D(-\beta N'x).}
\end{equation}
Indeed factor \(1+\Tr'x+N'x\) at
\(1+\Tr'x\). The remaining increment is ordinary
because \(2(m-w)\ge m\), and its denominator can be deleted
because \(3(m-w)-s\ge1-w\).
Writing \(Q(x)=\psi_D(\beta x^2/2-u_Dx)\), the identity
\((\Tr'x)^2-2N'x=\Tr'(x^2)\)
therefore gives the lifted refinement with the same embedded offset
\(u_D\).

We apply the formal norm law \eqref{calc:110a} to these
refinements. That law holds for every totally ramified quartic and
every ordinary source offset, and includes the unramified valuation
sign. For the two correcting characters it gives
\[
 \widetilde\mu_{D'}(x)=(-1)^{v_{D'}x}\mu_D(N'x),
                         \qquad x\in D'^\times.
\]
Its use here requires only the refinement identity just proved;
the independent exact-relation calculation in \eqref{calc:110a} establishes
the norm law on all endpoints, including those with coefficient in
\(K\setminus F\). Multiplying by \(\widetilde\Lambda\) cancels
the two valuation signs and gives exactly
\(\theta\circ N'\), with its full character on \(D'^\times\).

\proofstep{1}{Rank-two factor and norm endpoints}\hypertarget{proofstep:3307891}{}  Write \(T=\Ind_{W_K}^{W_F}\xi\). If \(\xi\) is invariant under
the involution, it factors through the norm and \(T\) is the sum
of the two extensions. Multiplicativity then gives the result from
the two scalar tests, both of height \(\Sw\xi\).
Otherwise the local odd-source integral gives \(w_F(\Pi\times\tau)=w_K(\widetilde\Pi_K\,\xi)\) for the above compact label. The endpoint proof in step~\hyperlink{proofstep:3204449}{(4)} of the proof of Lemma~\ref{calcs:D1.1} uses only the odd quartic ordinary compact type in this compact identity. With \(c\) an ordinary coefficient of \(\xi\), below \(s/4\) the two field endpoints are \(N_{D'/D}(\beta+c)\) and \(N_{D'/K}(\beta+c)\), the latter of odd valuation \(-s\). Hence the quadratic compact label \((-1)^{v_K}\xi\) supplies the sign of \(\widetilde\Lambda(\beta+c)\), and the trace phase is \(\psi_F(2\Tr_{D/F}\beta+4\Tr_{K/F}c)\). Above \(s/4\), relative to the fourth power of the test standard root, the quadratic unit is \(N_{D'/K}(\beta+c)/c^4\) and the source endpoint over \(K\) has even valuation. The same norms and the raw trace give the upper scalar formula over \(K\). These are the integral identities for the unramified quadratic type, including even levels and scalar-leading twists. The depth of \(\xi\) is integral so equality with \(s/4\) cannot occur. The scalar theorem over \(K\) and the norm compatibility just proved identify the factor with \(w_K((Y|_{W_K})\xi)\). Induction with \(\lambda_{K/F}^4=1\) gives the exact signed ground factor. Both Euler factors are one, and both conductor exponents equal \(8+8\max(s/4,\Sw\xi)\).
\end{proof}

\begin{lemma}[Separated ramified quadratic tests]\label{calcs:D1.6}
Take the quartic pair at a common coefficient as in
Proposition~\ref{calcs:D1.5}. Let \(H/F\) be ramified quadratic
of break \(j\), and let the irreducible test \(\Ind_{W_H}^{W_F}\xi\)
have odd Swan conductor \(B\). For \(B\ge4j+1\), any ordinary
coefficient of \(\xi\) at its strict midpoint also presents the
compact test over \(H\), with the two field labels agreeing on
\(U_H^{2j+1}\). The full signed comparison holds if
\begin{equation}\label{calc:18}
\fitmath{.86\linewidth}{B\ge4j+1,\qquad |s-2B|>2\max(j,w-j).}
\end{equation}
The common Artin conductor is \(8+\max(2s,4B)\).
\end{lemma}
\begin{proof}
\proofstep{1}{The common quadratic coefficient}
Set
\[
 m_H=(B+1)/2,\qquad a=\lfloor B/4\rfloor+1,\qquad
 J=\lfloor(B-j)/2\rfloor+1,\qquad L=\lceil(B-j)/2\rceil .
\]
Choose any ordinary coefficient $c$ of $\xi$ on $U_H^J$ for the
raw trace character. Such coefficients exist by duality since
$\Sw_H\xi=B-j$ and $2J>B-j$, and $v_Hc=-B$.
We verify that the corresponding rank-two compact type admits
this same field and coefficient, and determine the part of the
field label needed below.

Start with an ordinary compact presentation of the rank-two
correspondent, with coefficient $c'$ in a possibly different
quadratic field. Write $p,n$ and $p',n'$ for the respective
traces and norms of $c,c'$. The compact calculation of
\eqref{calc:287c}, with odd Swan $B$, gives the standard root
quotient $\chi(n')^{-1}$ for all twists of Swan at most $a-1$.
The arithmetic quotient is $\chi(n)^{-1}$. Indeed translation by
$U_H^J$ in the Tate integral at $c$ leaves the residual units
$U_H^L$ since $J+L=B+1-j$. Their norms lie in $U_F^a$ by
$L\ge a$ and $\lceil(L+j)/2\rceil\ge a$, so the twist is
trivial throughout the residual sum. The induction constant cancels.
Varying these twists gives $v_F(n'/n-1)\ge a$. On $U_F^a$
both field labels are ordinary since $2a\ge m_H\ge J$, and
$\kappa_{H/F}$ is trivial since $a>j$. The determinant comparison
therefore gives $v_F(p'-p)\ge1-a$.

Use the power bases for $\varpi=\pi^{m_H}c$ and
$\varpi'=\pi^{m_H}c'$, with $\pi$ a uniformizer of $F$.
Both are uniformizers, so identifying these bases identifies the
lattice chains. The differences in the linear and constant
coefficients of the uniformizer polynomials have doubled ground
orders at least $1+m_H$ and $2+m_H$, respectively, by
$B+2-2a\ge m_H$ and $2a\ge m_H$. Thus the two multiplication
matrices of the uniformizers differ in $\frP^{1+m_H}$, with
$\frP$ the period-two radical. The matrices of $c,c'$ differ
in $\frP^{1-m_H}$, preserving the matrix character on
$1+\frP^{m_H}$. Further, the matrices of $u+v\varpi$ and
$u+v\varpi'$ for $u,v\in F$ differ in
$\frP^{i+m_H}$ at every finite
$i=\min(2v_Fu,2v_Fv+1)$. The two extended inducing groups
therefore coincide. Restricting the given inducing character
to $H^\times$ gives a label $\lambda$ ordinary at $c$ on
$U_H^{m_H}$.

For $x\in F^\times$ with $v_H(x/c)>j$ put $h=-v_Fx$.
If $h>0$, choose a scalar character of height $h$ and ordinary
coefficient $x$. Now $h<(B-j)/2$, so $L>h$ and the trace
of $\pp_H^L$ has order $>h/2$. On $U_H^L$ the norm pullback
is exactly $1+y\mapsto\psi_H(xy)$, since the quadratic term
has order at least $L$. Hence the arithmetic Tate sum shifted
from $c$ to $c+x$ has unchanged residual phase. Its standard
root quotient is the right side of \eqref{calc:287c} with field
label $\xi$ and coefficient $c$. Comparing with the compact
formula using $\lambda$ shows that $\lambda/\xi$ kills
$1+x/c$. For $h\le0$ this follows from the ordinary laws.
Finally every element of $U_H^{2j+1}$ is a product of an
element of $U_F^{j+1}$ and such an endpoint (allowing $x=0$),
by the distinct valuation classes of $1$ and $1/c$.
The determinant identity on $F^\times$ therefore gives
$(\lambda/\xi)|_{U_H^{2j+1}}=1$.

\proofstep{2}{The two residual lattices}
Write \(H/F\) for the inducing extension,
\(T=\Ind_{W_H}^{W_F}\xi\) for the test and \(\tau\) for its
local rank-two correspondent. Let \(\Pi,Y,\beta\) be the compact
representation, parameter and coefficient of the quartic pair.
The two gap bounds in \eqref{calc:18} ensure that the shallower
character is ordinary on the whole support of the deeper Tate integral.

Write \(E=DH\), \(j_D\) for the quadratic break of \(E/D\), \(w_H=v_E(\mathfrak D_{E/H})-3\), and \(W=2w+j_D=4j+w_H\). All valuations below are integral on their named fields. The raw character \(\psi_E=\psi_F\circ\Tr_{E/F}\) has conductor ideal \(\pp_E^{1-W}\). Keep $\beta$ and take $c$ as above, ordinary for
$\xi$ on $U_H^J$. Thus $v_E\beta=-2s,\ v_E c=-4B$ and
the compact field label $\lambda$ satisfies
\begin{equation*}
\fitmath{.987\linewidth}{(\lambda/\xi)|_{F^\times}=\kappa_{H/F},\qquad
  (\lambda/\xi)|_{U_H^{2j+1}}=1,\qquad
  (\lambda/\xi)(1+x/c)=1
  \quad(x\in F,\ v_H(x/c)>j).}
\end{equation*}
For nonzero \(x\) the last unit has odd leading grade. For the source pair the fixed-coefficient argument at the start of
the preceding proof gives \((\theta/\Lambda)|_{F^\times}=\Delta\),
the quartic discriminant character, and triviality on
\(U_D^N,\ N=\lceil4w/3\rceil\). In fact only the kernel
\(U_D^{2w+1}\) is needed for the two units below.

We may assume \(s/3\le B\le3s/4\); the two outer rank-two theorems give the result otherwise. Put \(a=\min(j_D,w-1)\). On \(E^\times\), \(\theta_E=\theta\circ N_{E/D}\) is ordinary at \(\beta\) on \(U_E^{s-a}\). Indeed the trace of its increment lies in \(\pp_D^{(s+1)/2}\) by \(a\le j_D\), and its quadratic norm has \(D\)-grade at least \(s-a>s-w=\Sw_D\theta\). Similarly \(\xi_E=\xi\circ N_{E/H}\) is ordinary at \(c\) on \(U_E^{2(B-j)+1}\). Its trace is in \(\pp_H^{\lfloor(B-j)/2\rfloor+1}\) by \(w_H\ge1\). All higher elementary terms of the norm have grade \(>B-j=\Sw_H\xi\). These verifications also give the ordinary laws for the products, on the deeper of the two groups.

For an ordinary character \(\phi\) with raw coefficient \(z\) on \(U_E^A\), summation over this subgroup in the Tate integral restricts the variable to \(z(1+y)\), \(v_E y\ge -v_E z+1-W-A\). If a shallower character \(\nu\) is ordinary with coefficient \(z'\) throughout this residual lattice and on \(U_E^A\), the two sums for \(\phi\nu\) and \(\phi\) have identical residual phases. Their exact ratio is
\(\phi(1+z'/z)^{-1}\nu(z+z')^{-1}\psi_E(z').\)
The condition that the shallower ordinary group contains the support is the same in either direction:
\(g=|s-2B|\ \ge W-2j-a .\)
Indeed for the deeper source the residual exponent is \(s+1-W+a\), and for the deeper test it is \(2(B+j)-W\). Both are at most their respective initial exponents, since \(W-1\ge2a,\ w_H\ge1\). They are positive in the comparisons under consideration. The filtration in Step~1 of the proof of Lemma~\ref{calcs:D1.34}
gives $j_D=\max(j,4j-w)$, including $j=w/3$.
If \(j\le w/3\), \(j_D=j\) and the threshold is \(2(w-j)\). If \(j\ge w/3\), \(j_D=4j-w\) and it is \(\max(2(w-j),2j+1)\). Condition \eqref{calc:18} implies these inequalities in both cases.

\proofstep{3}{The field labels and the two signs} Write \(p=\Tr_{H/F}c,\ n=N_{H/F}c\), so \(v_F n=-B,\ v_Fp\ge(j-B)/2\). For \(s>2B\), the \(D\)-unit is \(1+p/\beta+n/\beta^2\); for \(s<2B\), it is \(1+(p/n)\beta+\beta^2/n\). In either case the two increments have \(D\)-grades at least \(g+2j\) and \(2g\). Both exceed \(2w\) under \eqref{calc:18}, so \(\theta/\Lambda\) is trivial on the unit. Over \(H\) the relevant unit is \(Z=N_{E/H}(1+c/\beta)\) or \(N_{E/H}(1+\beta/c)\). All terms of degree at least two have \(H\)-grade at least \(g>2j\). In the upper case the remaining unit is \(1+\Tr_{D/F}(\beta)/c\) of grade \(>j\), so its \(\lambda/\xi\) value is one. In the lower case put \(A=\Tr_{D/F}(\beta^{-1})\); factor \(1+Ac=\ell(1+x/c)\), \(\ell=1+Ap,\ x=-An/\ell\). Here \(v_F(Ap)\ge g/4+j/2>j\) and \(v_H(x/c)\ge g/2>j\) when \(A\ne0\). Thus \(\lambda/\xi\) is one on \(Z\) in this case as well.

For the lower test divide the compact pair factor by \(w_F(\Pi)^2\) in the odd quartic endpoint formula. It gives \(\Lambda(N_{E/D}(1+c/\beta))^{-1}\lambda(N_{E/H}(\beta+c))^{-1}\psi_E(c)\). The ground multiplier in \(N_{E/H}(\beta+c)=N_{D/F}(\beta)Z\) contributes precisely \(\kappa_{H/F}(N_{D/F}\beta)^{-1}\) in the comparison of \(\lambda,\xi\). Since \(s=2B+g>8j\), the scalar endpoint gives \(w_F(\Pi\kappa_{H/F})/w_F(\Pi)=\kappa_{H/F}(N_{D/F}\beta)^{-1}\). These signs cancel on passing to the reference \(w_F(\Pi)w_F(\Pi\kappa_{H/F})\). The remaining expression is exactly the Tate ratio with deeper character \(\theta_E\). Its reference has already been matched.

For the upper test the reference is \(w_F(T)^4=w_F(\tau)^4\). On \(H\) the permutation augmentation of \(E/H\) has break \(w_H/3\), strictly below \((B-j)/2\): \(B\ge s/3>2w,\ B>4j,\ w_H\le2w\). Local stability for the virtual rank-zero permutation difference at \(\xi\) therefore gives the factor \(\Delta(n)^{-1}\) on returning to \(F\). Indeed the restricted determinant equals \(\Delta\circ N_{H/F}\), and the induction constants cancel in the permutation ratio; the fourth power of the quadratic induction constant is one. This factor cancels the central difference \(\theta(n)/\Lambda(n)=\Delta(n)\). Substitution of the two matched unit values makes the Tate ratio with deeper \(\xi_E\) equal to the compact upper endpoint, including \(\psi_E(\beta)=\psi_F(2\Tr_{D/F}\beta)\). The two factors have the asserted conductor and trivial Euler factor by their distinct slopes. This proves \eqref{calc:18}.
\end{proof}

\begin{proposition}[All translates of sufficiently shallow quadratic cores]\label{calcs:D1.7}
For the same quartic pair at a common coefficient with all scalar
factors matched, let a twist-minimal quadratic core have positive half-integral depth \(B_0/2\), with \(B_0\) odd. All its scalar translates have matching factors if \(3B_0\le s\). In particular all primitive quadratic tests and their translates are covered when \(s\ge18e-3\).
\end{proposition}
\begin{proof}
Write \(T_0,\tau_0\) for the twist-minimal quadratic pair and
\(t_0=B_0/2\) for its depth. We include the boundary \(t_0=s/6\).

Let \(\chi\) have height \(h\), ordinary coefficient \(c\), zero in the tame or unramified case. Write \(d=s/4,\ \lambda=\max(d,h),\ z_0=\beta+c\), and \(n=\det B_{\tau_0},\ \Omega=\det T_0\), where \(B_{\tau_0}\) is its signed compact coefficient. In fact the two relative factors for the quartic twisted by \(\chi\), relative to the product of its standard factor and its \(\Omega\)-twisted standard factor, are
\begin{equation}\label{calc:19}
\fitmath{.86\linewidth}{\psi_F\bigl(n\Tr_{D/F}(z_0^{-1})\bigr)}
\end{equation}
whenever \(2\lambda\ge3t_0\). Here \(\lambda>t_0\); equality \(2\lambda=3t_0\) can occur only for \(\lambda=d\).

The \hyperlink{odd-relative-compact}{relative compact identity}
in Lemma~\ref{calcs:D1.5-204-21984} applies with \(C_0=B_{\tau_0}\).
That calculation uses only the ordinary law and the two orders
of compact integrals. In particular its strict estimate on the
quadratic error at equality uses \(2d\notin\mathbf Z\).
For use below the twisted field label is ordinary at \(z_0\)
on \(U_D^{(s+1)/2}\) if \(h<d\), and on \(U_D^{2h}\) if \(h>d\)
by the norm calculation of Lemma~\ref{calcs:D1.5-204-26925}.

For the arithmetic identity, take a common finite quotient after unramified normalization, including the normal closure of \(D\) and the test, and take its odd-index tame Sylow field \(K/F\). Put \(r=e(K/F),\ i=rw/3,\ R=DK,\ t_K=rt_0,\ \lambda_K=r\lambda\). Over \(K\) the quartic permutation group is a 2-group with transitive wild four-group, so there is a quadratic flag in \(R/K\). Both steps are ramified with break \(i\). Indeed the action has just the one positive break \(i\), wild inertia is transitive on the two blocks, and the augmentation of the degree-four action has Swan \(3i\). The first quadratic has break \(i\), and transitivity of the different gives \(i\) also for the second. The trace character from \(K\) has raw conductor ideal \(\pp_R^{1-3i}\). The line inducing the twisted quartic over \(K\) has Swan \(L=4\lambda_K-3i\): the ground line has Swan \(s-w\) for \(h<d\) and \(4h-w\) for \(h>d\), and \(R/D\) is tame of ramification index \(r\).

Indeed \(D\) and \(K\) are linearly disjoint by their coprime
degrees. By restriction and induction in virtual dimension zero,
the arithmetic ratio over \(K\) is the root over \(R\) of this
line times \(W(T_0)|_{W_R}\), where \(W(T_0)=T_0-1-\det T_0\).
The determinant and dimension of the virtual factor are trivial.

If \(t_K<i\), the restriction of \(T_0\) to \(R\) has depth at most \(t_K\). Here \(L>2t_K\), since \(\lambda\ge d>3w/2\). Determinant-relative stability makes the arithmetic quotient one. Also \(v_F(n\Tr(z_0^{-1}))\ge -2t_0+\lambda+w/4>0\), so \eqref{calc:19} is one. For \(t_K\ge i\), the test over \(R\) has depth at most \(4t_K-3i\), and
\(2L-3(4t_K-3i)=8\lambda_K-12t_K+3i>0 .\)
The positive term \(3i\) permits the ground equality \(2\lambda=3t_0\). The recorded rank-two high scalar formula over \(R\) for \(W(T)=T-1-\det T\) gives the raw phase at \(a_R^2 A_{T_R}/z\), where \(a_R\) has valuation \(-3i\) to normalize the additive character and \(z\) is any genuine raw ordinary coefficient on \(U_R^{\lfloor L/2\rfloor+1}\). The two quadratic restriction inequalities in Lemma~\ref{calcs:D1.4} give
\(v_R(a_R^2A_{T_R}-A_{T_K})\ge -6t_K-2i .\)
For the first step double the bound \(-3t_K-i\). For the second use the upper depth \(2t_K-i\) and multiply by the square of the first normalizer, of \(R\)-grade \(-4i\). Replacing the numerator by \(A_{T_K}\) therefore changes the phase by one, since \(v_R(z^{-1})=4\lambda_K\ge6t_K\) and \(-2i\ge1-3i\). The tame rank-two scalar comparison gives \(v_K(A_{T_K}-n)\ge-3t_K/2\). The trace of \(z^{-1}\) has \(K\)-valuation at least \(\lambda_K+3i/4\) by the quartic different. This also kills the substitution error, including equality.

It is important that \(z_0\) may require adjustment at the actual midpoint of the \(R\)-line. Put \(A=(s+1)/2\) for \(h<d\) and \(A=2h\) for \(h>d\). On \(U_R^{rA}\) the true line is ordinary at \(z_0\): the tame trace to \(D\) has grade at least \(A\), and the higher norm terms have grade at least \(2A>\Sw_D(\theta(\chi\circ N_{D/F}))\). As \(rA\ge\lfloor L/2\rfloor+1\), trace duality gives \(v_R(z-z_0)\ge1-3i-rA\). Consequently
\begin{equation*}
\fitmath{.987\linewidth}{v_R\bigl(n(z^{-1}-z_0^{-1})\bigr)
           \ge1-3i+r(8\lambda-8t_0-A)\ge1-3i .}
\end{equation*}
For the last bound use \(t_0\le2\lambda/3,\ A\le2\lambda+1/2,\ \lambda\ge s/4\ge7/4\). Thus \eqref{calc:19} uses the ground coefficient. Trace transitivity gives its \([K:F]\)-th power over \(K\). Apply Lemma~\ref{lem:loc-signed-descent} with
\(V=Y\chi,\ W=W(T_0)\). The sole break \(\lambda\) of \(V\)
exceeds \(t_0\), which bounds all breaks of \(W\).
Its determinant is one, the phase in \eqref{calc:19} has
two-power order, and \([K:F]\) is odd. The lemma therefore gives
the signed identity over \(F\).

Both scalar factors in the denominator of \eqref{calc:19} are already matched. If \(3B_0\le s\) then \(3t_0\le2d\le2\lambda\) for every \(\chi\). Finally the proved dyadic bound \(B_0\le6e-1\) for a primitive minimal core gives the stated uniform primitive threshold.
\end{proof}

\begin{lemma}[Scalar translates of ramified inductions]\label{calcs:D1.8}
For the same quartic pair, let a ramified quadratic core have odd Swan conductor
\(B_0\ge4j+1\), where \(j\) is the break of the inducing field.
For a scalar of height \(h>\max(B_0/2,s/4)\), put
\(\delta=2h-B_0\) and \(g=4h-s\). Its translated test has the
signed comparison if
\begin{equation}\label{calc:20}
\fitmath{.86\linewidth}{\delta>\max(j,w-1) \qquad\text{or}\qquad
            g>\max(4j,2w).}
\end{equation}
The remaining cases lie in bounded intervals about the quartic depth.
\end{lemma}
\begin{proof}
Keep the same quartic family and corrected parameter \(Y\).
Write \(T_0=\Ind_{H/F}\xi_0\), \(t_0=B_0/2\), \(d=s/4\)
and \(h=\Sw\chi\).
For \(t_0<h<d\), the comparison for \(\chi T_0\) holds whenever \(s-2B_0>2\max(j,w-j)\), by applying \eqref{calc:18} to the source twisted by \(\chi\). Its new coefficient is \(\beta+c_\chi\) of the original odd valuation, its field label is \(\Lambda(\chi\circ N_{D/F})\), and its inducing character is \(\theta(\chi\circ N_{D/F})\) by scalar matching and uniqueness of the bounded correction. For \(h<t_0\) the twisted test still has odd Swan \(B_0\)
and the same inducing field. Hence \eqref{calc:18} applies under
the same separation condition.

\proofstep{1}{The relative compact factor}
Assume now \(h>\max(t_0,d)\). Let \(q=c_\chi,\ c=c_0\in H\) be common ordinary data for \(T_0\), \(p=\Tr_{H/F}c,\ n=N_{H/F}c,\ z=\beta+q,\ \Omega=\det T_0,\ E=DH\). Write \(\nu=\theta(\chi\circ N_D)\) and \(\Gamma=\Lambda(\chi\circ N_D)\) on \(D\), using \(N_D=N_{D/F}\). They are ordinary at \(z\) on \(U_D^{2h}\), have \(\Sw_D\nu=4h-w\), and have the original ratio \(\nu/\Gamma=\theta/\Lambda\).
Indeed for $x\in\pp_D^{2h}$ the trace has valuation $\ge h/2+w/4>h/2$.
At $v_D(x)=2h$ the possible grade-$h$ term of $e_2(x)$ is zero.
The four conjugates have the same leading digit because wild
inertia acts transitively and trivially on each graded quotient
of the normal closure. The six pair products therefore cancel
in the residue field. All higher norm terms have valuation $>h$. Denote the compact label of \(T_0\) by \(\lambda_0\).

The exact compact factor relative to the two quartic scalar factors at \(\chi,\chi\Omega\) is
\begin{equation}\label{calc:21}
\fitmath{.86\linewidth}{\Gamma\!\left(1+\frac{n}{z(z+p)}\right)^{-1}
       \frac{\Omega(N_D(1+p/z))}
            {\lambda_0(N_{E/H}(1+c/z))}.}
\end{equation}
This is the \hyperlink{odd-relative-compact}{compact identity}
in Lemma~\ref{calcs:D1.5-204-21984}, before its final
linearization. Indeed \(N_{E/H}(z)=N_D(z)\) and
\(\lambda_0|_{F^\times}=\Omega\), so the two norm quotients
there give exactly the last two terms here. No inequality
between \(2h\) and \(3t_0\) is needed.

\proofstep{2}{Separation from the quadratic core}
Suppose \(\delta>\max(j,w-1)\). With \(a'=\min(j_D+1,w-1)\), the norm pullback \(\nu_E\) is ordinary at \(z\) on \(U_E^{4h-a'}\). The trace to \(D\) has grade at least \(2h\), and the quadratic norm has grade \(>4h-w\). The pullback of \(\xi_0\) is ordinary at \(c\) on \(U_E^{2(B_0-j)+1}\) as in \eqref{calc:18}. The residual lattice for \(\nu_E\) starts at \(4h+1-W+a'\); it is in this latter ordinary range since \(2\delta\ge W-2j-a'\), using the break formula \eqref{calc:84c}. Thus the quotient of the Tate factors on \(E\) uses the raw coefficients \(z,c\) without any remaining finite sum.

For the two scalar references over \(F\), first \(w_F(Y\chi\kappa)/w_F(Y\chi)=\kappa(N_Dz)^{-1}\), where \(\kappa=\kappa_{H/F}\). The character \(\kappa\circ N_D\) has break \(j_D\), below the unit support \(2h+1-w\), since \(2h>B_0\ge4j+1\) and \(2h>3w\). Second, \(\Omega\circ N_D\) is ordinary at \(p\) on \(U_D^{B_0+1}\). The trace there has ground grade \(>t_0/2\); all higher elementary terms have grade \(>t_0\). The inequality \(\delta\ge w\) puts this character in its ordinary range on the full support \(2h+1-w\). Thus
\begin{equation*}
\fitmath{.987\linewidth}{\frac{w_F(Y\chi\Omega)}{w_F(Y\chi)}
       =\nu(1+p/z)^{-1}\Omega(N_D(z+p))^{-1}\psi_D(p).}
\end{equation*}
Divide the \(E\)-quotient with coefficients \(z,c\) by these references, using induction in virtual dimension zero. The phases \(\psi_E(c),\psi_D(p)\) cancel, and the ground values cancel by \(\xi_0|_{F^\times}=\Omega\kappa\). What remains is \eqref{calc:21} with \(\nu,\xi_0\) in place of \(\Gamma,\lambda_0\). The first unit has \(D\)-grade \(4\delta\ge N\), so \(\nu/\Gamma\) is one there. The last norm is \(1+Ac\bmod U_H^{2\delta}\), \(A=\Tr_{D/F}(1/z)\) of \(F\)-grade at least \(h\). Factor as in \eqref{calc:18}: \(v_F(Ap)\ge(\delta+j)/2>j\) and the remaining \(1+x/c\) has \(H\)-grade at least \(\delta>j\). Since \(2\delta>2j\), the same rank-two label lemma identifies the last factors. This proves the first assertion of \eqref{calc:20}.

\proofstep{3}{Separation from the quartic}
For the second assertion use the original quartic and the complete test directly. Put \(c'=q+c,\ \xi=\xi_0(\chi\circ N_{H/F}),\ \lambda=\lambda_0(\chi\circ N_{H/F})\), with \(v_Hc'=-2h\). The character \(\xi\) is ordinary at \(c'\) on \(U_H^{h+1}\), by the quadratic norm expansion for \(\chi\), and has Swan \(2h-j\). Its pullback to \(E\) is ordinary at \(c'\) on \(U_E^{4h}\): the trace has \(H\)-grade at least \(h+1\) by \(w_H\ge1\), and higher norm terms have grade \(\ge2h>2h-j\). The raw coefficient of the original \(\theta_E\) is \(\beta\) on \(U_E^{s-a}\), \(a=\min(j_D,w-1)\). For the deeper test the residual exponent is \(4h+1-W\). The condition \(g>\max(4j,2w)\) puts it in \(U_E^{s-a}\), since \(W-a-1=\max(2w-1,w+j_D)\le\max(4j,2w)\). The resulting Tate formula uses \(\beta,c'\) throughout. Its two principal endpoints \(N_{E/D}(1+\beta/c')\) and \(N_{E/H}(1+\beta/c')\) have grades at least \(g\) in \(D\) and \(\lceil g/2\rceil\) in \(H\). These bounds kill both \(\theta/\Lambda\) and \(\lambda/\xi=\lambda_0/\xi_0\). The permutation reference is stable because \(2h-j>2w_H/3\), and its unramified discriminant sign cancels on the ground norm as in \eqref{calc:18}. A true midpoint coefficient of \(\xi\), if different from \(c'\), has the same valuation and the same unramified discriminant value. The exact unlinearized compact upper resultant at \(q+c\) now agrees. This proves \eqref{calc:20}.

\proofstep{4}{Remaining depth gaps for quadratic tests}\hypertarget{proofstep:3329448}{}  Suppose \(s>6w\) and \(s>24e\). Every remaining rank-two test is a scalar translate of a twist-minimal core induced from a ramified quadratic field of break \(j\). Its odd Swan \(B_0>s/3>8e\) automatically satisfies \(B_0\ge4j+1\). Indeed smaller cores, primitive tests, and inductions from the unramified quadratic are already settled. Thus the true inducing field is available for every remaining test. If \(t\) is its total depth and \(B_0/2\) its minimal depth, the only gaps left satisfy
\begin{equation}\label{calc:22}
\fitmath{.86\linewidth}{|s-4t|\le\max(4j,2w),\qquad
                   |s-2B_0|\le\max(4j,2w).}
\end{equation}
For \(t=t_0\) this follows from \eqref{calc:18}. For \(t=h<d\), apply \eqref{calc:18} to the shifted source. For \(t=h>d\) with \(h>t_0\), both inequalities \eqref{calc:20} must fail, so \(g\le\max(4j,2w)\), \(\delta\le\max(j,w-1)\), and \(s-2B_0=2\delta-g\) gives the second bound. Since \(j\le2e\) and \(w<6e\), both widths in \eqref{calc:22} are at most \(12e\), independently of \(s\). This replaces the interval of possible depths growing linearly in \(s\) by a bounded interval about \(s/4\) for both the test and its minimal core. The inner signed identities will follow from Proposition~\ref{calcs:D1.48}--\ref{calcs:D1.49}.
\end{proof}

\subsection{Simultaneous reduction of the two phases}

\begin{proposition}[Simultaneous reduction of the two conductors]\label{calcs:D1.9}
Put \(C_F=320(e+1)\). For a remaining ramified quadratic comparison with \(s>C_F\), the quartic Swan conductor can be lowered by eight and the minimal quadratic Swan conductor by four over the same defining fields, preserving the signed discrepancy. In the scalar-leading case the scalar height decreases by two. Iteration reduces the outstanding comparisons to \(C_F-8<s\le C_F\).
\end{proposition}
\begin{proof}
We keep both defining fields \(D,H\) fixed and preserve the two
gaps of \eqref{calc:22}. The bound \(C_F\) suffices for the quadratic
approximation. The final comparison in the bounded range remains
to be proved.

We give the transport argument because invariance of the scalar correction alone does not transport rank-two factors. In view of \eqref{calc:18}--\eqref{calc:22}, there are two forms of test to consider. The first is a test of odd Swan \(B_0\), with common quadratic inducing field and ordinary coefficient \(c\in H\). A dominating scalar of height \(h<d=s/4\) can first be moved to the quartic, as above. The second is an upper test \(\chi T_0\) of height \(h>\max(d,B_0/2)\), with ordinary coefficient \(q\in F\) for \(\chi\); take \(z_T=q+c\). In the first form put \(z_T=c\). In both put \(z=\beta+z_T,\ E=DH\). The valuations in the rest of this proof are scaled by \(v_F(\pi)=1\). One has \(|B_0/2-d|\le3e\), and in the second form \(|h-d|\le3e\). The depths of \(\beta,z_T,z\) are therefore within \(3e\) of \(d\). There can be no cancellation in \(z\), since its two summands have different valuations. Both scalar differences of \eqref{calc:22} are preserved by the proposed shift, as are the type of test and the sign of its depth difference.

\proofstep{1}{Transport on deep units}\hypertarget{proofstep:3333240}{}  For a field \(M\) among \(F,D,H,E\) write \(\psi_M=\psi_F\circ\Tr_{M/F}\), and, for a character \(\phi\) with a specified raw coefficient \(a\), define the normalized endpoint factor
\(K_M(\phi,a)=w_M(\phi)\phi(a)\psi_M(-a).\)
We use \(u=e+1,\ R=\lceil d/2\rceil+3u,\ L=\lfloor d/2\rfloor-11u\). For coefficients with \(-v(a)\in[d-5e,d+5e]\), and a character ordinary at \(a\) on \(v(x)\ge R\), prescribe a character at the lowered coefficient \(a'=\pi^2a\) by
\begin{equation}\label{calc:23}
\fitmath{.86\linewidth}{\phi'(1+x)=\phi(1+\pi x)\psi_M\big((\pi^2-\pi)ax\big),
                               \qquad v(x)\ge L-1.}
\end{equation}
This prescription is multiplicative. In its multiplication quotient the argument of \(\phi\) is \(1+(\pi-\pi^2)xy/((1+\pi x)(1+\pi y))\). Its increment is ordinary by \(2(L-1)>R\); after cancellation the remaining cubic terms are killed since \(3(L-1)>d+5e\). Indeed \(L-1>d/2-11u-2,\ R<d/2+3u+1\), so the two
surpluses exceed \(d/2-25u-5\) and \(d/2-33u-6-5e\), respectively.
Both are positive for \(d>80u\). Extend to the field multiplicative group. Conversely, for an already prescribed lowered character ordinary at \(a'\) on \(v(x)\ge R-1\), the same formula solved for \(\phi(1+y)\) on \(v(y)\ge L\) gives a character there, extendible to the field. The inverse multiplication check is identical: the two increments after \(x=y/\pi\) have valuation at least \(L-1\), their product is in the ordinary range, and the denominator correction is killed by the cubic estimate. The stated ordinary laws transfer in either direction by \eqref{calc:23}.

For every pair related by \eqref{calc:23},
\begin{equation}\label{calc:24}
\fitmath{.86\linewidth}{K_M(\phi',\pi^2a)=K_M(\phi,a).}
\end{equation}
Indeed the raw additive conductor ideal has normalized valuation \(\nu_M=(1-w_M)/[M:F]\), with \(w_M=0,w,j,W\) for \(F,D,H,E\), respectively; all these extensions are totally ramified. In particular \(-2u<\nu_M\le1\), since
\(W=\max(2w+j,w+4j)<14e\). Summing the Tate integral on the subgroup of grade \(R\) restricts its multiplicative residual variable to \(1+y\) with \(v(y)\ge -v(a)+\nu_M-R\), between \(L\) and \(R\). Indeed the lower cutoff lies strictly above \(d/2-5e-5u-1\)
and at most \(d/2+5e+1-3u\). For the lowered integral it is
\(-v(a)+\nu_M-R-1\), with upper cutoff \(R-1\). The map \(x\mapsto\pi x\) identifies the finite quotients and the residual unit phases by \eqref{calc:23}. Their normalized sums agree with the same sign, since Haar measures and the shell modulus contribute only positive real factors and the normalized factors have modulus one for unitary characters. Unramified absolute-value factors can be removed first. This proves \eqref{calc:24}.

Transport commutes with products when the raw coefficients are added, and with norm pullback when the embedded raw coefficient is used. For the latter, put \(N(1+x)=1+S_1+S_2+\cdots\) with \(S_i\) homogeneous of degree \(i\) in the conjugates. Compare \(\phi(1+\pi\sum S_i)\) with \(\phi(1+\sum\pi^i S_i)\). Their ratio is evaluated by the ordinary law; through degree two its additive argument is \(a(\pi-\pi^2)S_2\). The factor in \eqref{calc:23} at the norm contributes the opposite quadratic term, and its linear term is exactly the raw additive factor on the extension by trace. Everything else has degree at least three and is killed as above. In applying \eqref{calc:24} the norm pullbacks are indeed ordinary at grade \(R\): its trace stays in that grade, and the higher norm terms have normalized valuation at least \(2R>d+5e\), beyond the breaks of the input characters in these units. The deep law and \eqref{calc:24} are independent of the extensions chosen on shallower units.

\proofstep{2}{Lowering the quartic and quadratic coefficients}\hypertarget{proofstep:3336771}{}  Denote \(\mu_D=\theta/\Lambda,\ \mu_H=\xi_0/\lambda_0\), where \(\lambda_0,\xi_0\) are the genuine quadratic compact and Weil labels. Apply \eqref{calc:23} on \(D\) to the compact label at \(\beta\), and on \(H\) to the quadratic compact label at \(c\). The new compact coefficients \(\pi^2\beta,\pi^2c\) have the required odd valuations and the requisite matrix ordinary laws: their field cutoffs decrease by exactly \(v_D\pi=4\) and \(v_H\pi=2\), respectively, so \eqref{calc:23} transfers the old law. Take the new arithmetic labels to be the two lowered compact labels times the \emph{same} \(\mu_D,\mu_H\). Both corrections are trivial throughout the deep transport groups since they kill \(U_D^N,U_H^{2j+1}\) with \(N=\lceil4w/3\rceil\). Hence the arithmetic labels satisfy \eqref{calc:23} as well. For \(D\), \eqref{calc:23} contains the scalar conductor-translation law proved above on grade \((s-8+1)/2-w\). As in Proposition~\ref{calcs:D1.5-533-17114}, multiplication by
\(\pi\) identifies the refinements and both scalar deformations,
using the reciprocal coefficient on the upper line. The endpoint
class in \(A_N\) is unchanged. Thus the same \(\mu_D\) gives every lowered scalar comparison; uniqueness of the bounded correction identifies the constructed parameter.

We verify the rank-two assertion separately. The lowered line \(\xi_0'\) has Swan \(B'_0-j\), where \(B'_0=B_0-4\), from its ordinary law at \(c'=\pi^2c\). Its induction is irreducible: a reducible quadratic induction is \(\rho\oplus\rho\kappa\), and beyond Swan \(2j\) any such sum has even Swan. Its determinant equals the lowered compact central character because \(\mu_H|_{F^\times}=\kappa\). The discrepancy at the standard factor equals \(\lambda_{H/F}K_H(\xi_0',c')/\mu_H(c')\), the same as the old discrepancy by \eqref{calc:24} and \(\mu_H(\pi^2)=1\).

For scalar tests of height \(k'\) with \(|2k'-B'_0|>2j\), the corrected quadratic pair also matches. Below the quadratic depth, use the Tate subgroup of grade \((B'_0+1)/2\) over \(H\). Its residual grade \((B'_0+1)/2-j\) is at least \(k'+1\), where the norm-pulled scalar is ordinary at its ground coefficient \(a'\); for tame scalars use their trivial principal-unit law. The unit \(1+a'/c'\) is killed by \(\mu_H\), and the untwisted factor was just matched. Above that depth take the Tate subgroup of grade \(k'+1\) for the norm-pulled scalar; its residual grade \(k'-j\) is at least \((B'_0+1)/2\), where the lower inducing line is ordinary. Here \(k'>2j\). The stable permutation reference \(1+\kappa\) contributes \(\kappa(a')^{-1}\), cancelling the ground correction on \(a'\); \(\mu_H\) kills \(1+c'/a'\). This gives precisely the two compact rank-two scalar formulas.

For a remaining height put \(k=k'+2\), and lift the scalar test by \eqref{calc:23} backwards on \(F\) at \(a=a'/\pi^2\). The effective bound is \(|k-d|\le5e\) since \(|k-B_0/2|\le j\). Every ordinary coefficient used is valid on grade \(R\) (or \(R-1\) at the lowered level). Indeed the two ordinary cutoffs are
\(\lfloor k'/2\rfloor+1\) and \(\lfloor k/2\rfloor+1=\lfloor k'/2\rfloor+2\).
The latter belongs to \([L,R]\). Thus the inverse law gives the
higher scalar with its actual ordinary group and height \(k\). For the old or new data the lower scalar discrepancy is
\begin{equation*}
\fitmath{.987\linewidth}{\lambda_{H/F}\,K_H(\xi_0(\eta\circ N_{H/F}),c+a)\,
                         \mu_H(c+a)^{-1},}
\end{equation*}
and the upper discrepancy has in addition the divisor \(K_F(\eta,a)^2\). These follow directly from the compact rank-two endpoints; on the upper branch the reference is \(w_F(\eta)^2\), and \(N_{H/F}(c+a)=a^2N_{H/F}(1+c/a)\). Since \(v_Hc\) is odd, \(c+a\) has the greater of the two depths without cancellation. Products, norms and \eqref{calc:24} identify both discrepancies with those of the original genuine rank-two pair, including their signs. This proves all scalar tests for the lowered rank-two input. The local rank-two correspondence characterized by these tests identifies its compact label with the constructed induction. In the upper scalar-leading case apply \eqref{calc:23} directly on \(F\) also to \(\chi\), giving a true test \(\chi'T_0'\) of height \(h-2\) and the unchanged correction \(\mu_H\).

\proofstep{3}{Arithmetic discrepancy at the common endpoint}\hypertarget{proofstep:3340889}{}  If both inputs have odd Swan, the full compact root at \(z=\beta+c\) is
\[
 \psi_E(z)\Lambda(N_{E/D}z)^{-1}\lambda_0(N_{E/H}z)^{-1}.
\] Below the quartic depth this is the lower resultant; above it insert the odd quadratic standard endpoint into the upper resultant relative to \(w_F(T_0)^4\). Consequently the arithmetic-to-compact discrepancy is exactly
\begin{equation}\label{calc:25}
\fitmath{.86\linewidth}{\lambda_{E/F}\,
 \frac{K_E((\theta\circ N_{E/D})(\xi_0\circ N_{E/H}),z)}
      {\mu_D(N_{E/D}z)\mu_H(N_{E/H}z)} .}
\end{equation}
For an upper scalar-leading test use \(\xi=\xi_0(\chi\circ N_{H/F})\), \(z_T=q+c,\ z=\beta+z_T\). In \eqref{calc:25} replace \(\xi_0\) by \(\xi\) and multiply the right side by
\begin{equation*}
\fitmath{.987\linewidth}{\frac{\mu_H(z_T)^4}{\lambda_{H/F}^4K_H(\xi,z_T)^4}.}
\end{equation*}
Indeed the upper compact expression uses the quadratic unit \(N_{E/H}(z)/z_T^4\) and the actual standard factor \(w_F(T)^4\). Writing the latter by the Tate factor over \(H\) gives precisely this multiplier, with \(\psi_H(4z_T)\) supplying the missing additive term. The correction \(\mu_H\) is unchanged by the test twist.

Each \(K\)-factor is preserved by \eqref{calc:24}, since the needed pullbacks and products satisfy \eqref{calc:23}. In the denominator the new norm arguments differ by \(\pi^4,\pi^8\), and in the last multiplier \(z_T\) differs by \(\pi^2\). The values of both corrections are unchanged because their restrictions to \(F^\times\) are quadratic. The induction constants have the same fields and additive characters.

If \(B_0/2<h<d\) and \(\chi\) was moved to the quartic, transport
\(\chi\) as well. Its height is within \(3e\) of \(d\). The lowered
quartic coefficient is \(\pi^2(\beta+q)\), where \(q\) is ordinary
for \(\chi\). Untwist the lowered quartic by \(\chi'^{-1}\).
The coefficient becomes \(\pi^2\beta\) by the lower scalar law,
and the same norm twist is removed from its two field labels.
The scalar comparisons are preserved since they hold for every
character. Moving \(\chi'\) to the quadratic test restores the
original order of depths and gives the same pair factors on both
sides, now at scalar height \(h-2\).

Repeating the shift until \(C_F-8<s\le C_F\) proves the reduction at arbitrary conductor over this fixed field; if an intermediate test is already covered by a proved comparison its discrepancy is one immediately.
\end{proof}

\begin{lemma}[Independence of the inner discrepancy from the field labels]\label{calcs:D1.10}
In the high-conductor configurations of Proposition~\ref{calcs:D1.9}, fix both defining fields and ordinary coefficients, and fix the scalar character in the scalar-leading case. The remaining signed discrepancy is independent of both compact field labels. Its reference value at the fixed coefficients still requires evaluation.
\end{lemma}
\begin{proof}
Fix \(D,H,\beta,c\) and, for a test \(\chi T_0\), the scalar
\(\chi\). We include the extra multiplier of \eqref{calc:25} in
the scalar-leading case. We work at \(s>320(e+1)\). The same calculation applies whenever
the quadratic approximation and depth inequalities below hold.

We use the valuations and \(R,L\) of the simultaneous conductor shift. If \(\phi\) is one of the characters at raw coefficient \(a\), write \(\ell_\phi\) for a coefficient of \(\phi\circ\exp\) on \(v(x)\ge L-1\), with respect to \(\psi_M\). This exists by the local logarithm and additive duality. Put \(\gamma_M(a)\) equal to the Weil index of the quadratic character \(x\mapsto\psi_M(ax^2/2)\). Then
\begin{equation}\label{calc:26}
\fitmath{.86\linewidth}{K_M(\phi,a)=\gamma_M(a)\,
                 \psi_M\!\left(-\frac{(\ell_\phi-a)^2}{2a}\right).}
\end{equation}
In fact the last ordinary digits give \(v(\ell_\phi)=v(a)\) and \(v(\ell_\phi-a)\ge\nu_M-R\), where \(\nu_M\) is the raw conductor valuation. For the first assertion one can restrict to sufficiently deep ordinary units: the logarithm preserves the entire unit filtration there, and its top nontrivial digit gives the valuation of the additive coefficient. On \(v(x)\ge R\), \(v(a)+2R-e>0\), which gives the second assertion by the ordinary law. On \(v(x)\ge L-1\), truncating \(\log(1+x)\) after degree two gives
\begin{equation*}
\fitmath{.987\linewidth}{\phi(1+x)^{-1}\psi_M(ax)
             =\psi_M\big((a-\ell_\phi)x+a x^2/2\big).}
\end{equation*}
Indeed \(3(L-1)>d+5e\). The cubic denominator is a unit, and
\(v_F(n)\le2e(n-3)\) for \(n\ge4\), while \(L-1>2e\). Also
\[
 v(\ell_\phi-a)+2(L-1)-e>d/2-27u-5-e>0
\]
by the preceding bounds on \(R,L,\nu_M\). Summing this quadratic character over the subgroup \(v(x)\ge R\) localizes its full Gaussian integral to \(v(x)\ge-v(a)+\nu_M-R\), exactly the Tate support in \eqref{calc:24}. The phases therefore agree, and completing the square gives \eqref{calc:26} \cite[Appendix~A, Theorems~A.2(4) and~A.3(2)]{RangaRao}. Coefficients for products and norm pullbacks may be added or embedded, since \(\log N=\Tr\log\) on these deep units.

We prove the cancellation of label changes in a form applying to either field. Write \(K\) for \(D\) or \(H\), \(a\) for its unshifted odd coefficient \(\beta\) or \(c\), \(s_K=-v_K(a)\), \(m_K=(s_K+1)/2\), and \(w_K=v_K(\mathfrak D_{K/F})-([K:F]-1)\). Put \(N_K=\lceil4w/3\rceil\) for \(D\), and \(N_K=2j+1\) for \(H\). Its correcting character \(\mu_K\) is the arithmetic field label divided by the compact field label. Change that pair of labels at the given \(a\), writing the new logarithmic coefficient of its arithmetic line as \(\ell_K-a b\). Then \(v_K(b)\ge m_K-w_K\), since their quotient is one on \(U_K^{m_K}\), the logarithm preserves this deep ideal, and the raw annihilator has grade \(1-w_K-m_K\). The change of correction \(\zeta_K=\mu_K^{\rm new}/\mu_K^{\rm old}\) kills \(F^\times U_K^{N_K}\). Let \(Q_K(x)\) denote the old compact refinement \(\psi_K(ax)/\Lambda_K(1+x)\) on \(v_K x\ge m_K-w_K\). At these depths the arithmetic and compact labels agree.

Take first a ground scalar coefficient \(b_1\) giving an endpoint \(a+b_1\), and put \(y=ab/(a+b_1)\). The required variation is
\begin{equation}\label{calc:27}
\fitmath{.86\linewidth}{\zeta_K(a+b_1)=Q_K(y)^{-1}
                          \psi_F\big(b_1 e_{2,K/F}(y)\big).}
\end{equation}
Only endpoints generating \(K^\times/(F^\times U_K^{N_K})\) are needed, so take \(b_1=0\) or \(\big||v(b_1)|-|v(a)|\big|\le N_K/[K:F]\) with \(v(b_1)<0\). These can be taken by the grade-by-grade generation proof in the quartic case and by the two valuation classes in the quadratic case (ground gives the even grades). In fact grades strictly below \(N_K\) suffice. The nonzero probes
can therefore be taken within \(2e\) of the depth of \(a\), hence
within \(5e\) of \(d\). Equation \eqref{calc:27} is also the previously established \eqref{eq:calculation-73} for \(D\). For either degree it follows from the scalar comparisons and \eqref{calc:26}. Relative to the two scalar roots that can occur on the upper branch, only the joint \(K_K\) factor varies. If \(\ell_1\) denotes the scalar logarithmic coefficient, \eqref{calc:26} gives its variation as
\(\psi_K((\ell_K-a+\ell_1-b_1)y-(a+b_1)y^2/2)\). For \(b_1=0\) use zero also for \(\ell_1\). The scalar ordinary law at \(\Tr_{K/F}y\) and \((\Tr y)^2-\Tr(y^2)=2e_2(y)\) give \eqref{calc:27}. The trace bound justifying this use of the ordinary law is included next.

For the norm endpoint, let \(K'\) be the other field. Keep its raw coefficient \(a'\) and its character fixed. For variation on \(D\) take \(a'=z_T\) and the full test line. For variation on \(H\) take \(a'=\beta\), or \(a'=\beta+q\) and the quartic line times \(\chi\circ N_D\) if the test has a dominating scalar. In every case \(\lambda=-v(a)\) and \(\lambda'=-v(a')\) differ. Put
\begin{equation*}
\fitmath{.987\linewidth}{y=\frac{ab}{a+a'},\quad P(X)=N_{K'/F}(X+a'),\quad
 S=\Tr_{E/K}y,\quad Y'=\Tr_{E/K'}y.}
\end{equation*}
A useful bound even when \(K'/F\) is ramified is
\begin{equation}\label{calc:28}
\fitmath{.86\linewidth}{v(Y')\ge \frac{m_K}{[K:F]}+\max(0,\lambda'-\lambda)
                         >\lambda'/2 .}
\end{equation}
If \(\lambda'<\lambda\), expand \(y=b/(1+a'/a)\) in powers of \(a'/a\); if \(\lambda'>\lambda\), expand in \(a/a'\) starting with \(ab/a'\). Termwise the trace over \(K\) gains \(w_K/[K:F]\) in \(F\)-valuation by the trace ideal. This proves \eqref{calc:28} also for a ground scalar in \eqref{calc:27}. Since the other field character is ordinary above half its raw coefficient depth in the present configurations, its logarithmic offset satisfies
\(\psi_{K'}((\ell_{K'}-a')Y')=\psi_{K'}(a'(Y')^2/2)\). For an unshifted odd field label this uses its grade \(m_{K'}\); for \(z_T=q+c\) it uses \(U_H^{h+1}\), and for \(\beta+q\) it uses \(U_D^{2h}\). Here and in \eqref{calc:27} the approximation after the quadratic logarithmic term, including replacing \(\ell_{K'}\) by \(a'\) in that term, follows from the positive valuations in \eqref{calc:26}.

Every conjugate of \(y\) over \(K\) has valuation at least
\(v(b)\). Thus \(S\) lies in the domain of \(Q_K\), where
\[
 Q_K(S)^{-1}=\psi_K\big((\ell_K-a)S-aS^2/2\big).
\]
It follows from \eqref{calc:26} that the change of the joint \(K_E\)-factor on varying the \(K\)-label is exactly
\begin{equation}\label{calc:29}
\fitmath{.86\linewidth}{V(P)= Q_K(S)^{-1}\,
        \psi_K\big(a\,e_{2,E/K}(y)\big)\,
        \psi_F\!\left(\Tr_{K'/F}
                           (a' e_{2,E/K'}(y))\right).}
\end{equation}
Indeed its variation before taking traces is \(\psi_E((\ell_K-a+\ell_{K'}-a')y-(a+a')y^2/2)\), since the change of the logarithmic coefficient is \(-ab\). We use \eqref{calc:28} for the \(K'\)-linear term and use \(S^2-\Tr_{E/K}(y^2)=2e_{2,E/K}(y)\) for the \(K\)-terms. Formula \eqref{calc:29} also reduces to \eqref{calc:27} for a linear ground polynomial.

It remains to prove \(V(P)=\zeta_K(P(a))\). Express \(P(a)\) by the generating ground endpoints, so that \(\Phi(X)=P(X)\prod_{b_1}(X+b_1)^{n_{b_1}}\) satisfies \(\Phi(a)\in F^\times U_K^{N_K}\). In its splitting field use \(t_i=a/(a+d_i)\) for the roots written as \(-d_i\), with the appropriate integer multiplicities \(n_i\), including the roots from \(P\). The Taylor coefficients of \(\prod_i(1+t_i X)^{n_i}\) lie in \(\OO_K\), its linear one being \(T=a\Phi'(a)/\Phi(a)\). Denote its quadratic coefficient by \(E_2\). All are integral because the valuations of \(a,d_i\) differ. Multiply \eqref{calc:29} with the ground \eqref{calc:27} contributions. The quadratic law for \(Q_K\) gives
\begin{equation*}
\fitmath{.987\linewidth}{Q_K(Tb)^{-1}\,
 \psi_F\!\left(\Tr_{K/F}(a b^2 E_2)
                    +\sum_i n_i d_i\,e_{2,K}(t_i b)\right).}
\end{equation*}
The sum is over the conjugate orbits; each \(e_{2,K}\) uses the conjugates from \(K\) with that \(d_i\) fixed. The fields have disjoint normal closures for this purpose: the quadratic \(H\) is disjoint from the normal closure of \(D\). The term from \(e_{2,E/K}(y)\) in \eqref{calc:29} supplies precisely the pair products internal to \(P\).

For \(K=D\), the interpolation \eqref{eq:calculation-74}, \eqref{eq:calculation-76} applies unchanged to the ground rational function \(\Phi\). For \(K=H\), put \(\epsilon=\bar a/a-1\), of \(H\)-grade \(j\) by oddness of \(v_Ha\). Because \(\Phi(a)\) is ground times a unit of grade \(N_K\), the ratio \(\Phi(\bar a)/\Phi(a)\) differs from one by grade at least \(N_K+j\). In the integral Taylor series at \(\epsilon\) this gives \(T=-\epsilon E_2\bmod\pp_H^{2j}\). Hence for both fields, if \(p_a\) is the minimal polynomial, one has \(v_K(T)\ge w_K\) and \(E_2\equiv a p_a^{[2]}(a)T/p_a'(a)\bmod\pp_K^{w_K}\). In particular \(Q_K(Tb)=1\).

For completeness, the ordered-pair cancellation from \eqref{calc:10} uses only these two congruences and trace ideals. The remaining phase is additive in \(b\). Indeed the trace-product
terms in its polar form vanish by \eqref{calc:28}. The coefficient
of the product of the two arguments inside the remaining trace is
\[
 2a E_2-\sum_i n_i d_i t_i^2
 =a T^2-\sum_i n_i(a+d_i)t_i^2=a(T^2-T).
\]
This gives trivial phase since
\(-s_K+2(m_K-w_K)+w_K=1-w_K\). After replacing \(E_2\) by its congruence, the exponent equals, modulo \(\pp_F\),
\begin{equation*}
\fitmath{.987\linewidth}{\sum_{i<k}(X_i+X_k)
           \frac{X_iT_i-X_kT_k}{a_i-a_k},
           \qquad X_i=a_i b_i,\quad T_i=a_i\Phi'(a_i)/\Phi(a_i).}
\end{equation*}
The indices here run over the conjugates of \(a\). This follows by the divided difference of \(X/(X+d)\) and \(p_a^{[2]}(a_i)/p_a'(a_i)=\sum_{k\ne i}(a_i-a_k)^{-1}\). Check it on each valuation-basis monomial \(b=t a^m\), \(t\in F,\ 0\le m<[K:F]\). Expanding \(T\) in the same valuation basis, each of its terms has grade at least \(w_K\). The divided difference of each monomial, summed over the two orderings thanks to \(X_i+X_k\), is a sum of products of power traces minus single power traces as in \eqref{calc:10}. Every term has grade at least \(2v_K(b)-s_K+w_K+w_K\ge1\). Thus \(V(P)\prod_{b_1}\zeta_K(a+b_1)^{n_{b_1}}=1\). Since \(\zeta_K\) kills \(F^\times U_K^{N_K}\), this proves \(V(P)=\zeta_K(P(a))\).

The norm endpoint variation in \eqref{calc:25} has now cancelled the joint Gaussian variation. In the scalar-leading case the extra multiplier is unaffected by changing the quartic label. For a change of quadratic label its two variations also cancel: the scalar endpoint at \(z_T=c+q\) for the genuine rank-two pair gives the same variation for \(\mu_H(z_T)\) and \(K_H(\xi,z_T)\), because the scalar factor \(K_F(\chi,q)^2\) is fixed. This proves the claimed independence throughout the remaining interval. The proof leaves the reference value at each pair of field coefficients to be evaluated; independence alone does not determine its sign.
\end{proof}

\begin{lemma}[Independence from the dominating scalar label]\label{calcs:D1.11-1233-0}
In the scalar-leading remaining comparison, suppose \(s>320(e+1)\) and fix the dominating ordinary scalar coefficient of height \(h>\max(s/4,B_0/2)\). The signed discrepancy is independent of the character with that coefficient. This removes the scalar-label dependence but does not determine the remaining reference sign.
\end{lemma}
\begin{proof}
In the scalar-leading case of \eqref{calc:25}, fix a character
\(\chi\) with ordinary coefficient \(q\in F\) of height
\(h>\max(s/4,B_0/2)\). By the preceding lemma we may keep the
two compact field labels fixed.

Let \(\chi'\) be another such character. On the logarithmic lattice the quotient has an additive coefficient \(u\in F\) with \(v_F(u)\ge-\lfloor h/2\rfloor\): the quotient is trivial on \(U_F^{\lfloor h/2\rfloor+1}\), and the logarithm maps that deep group onto the ideal of the same grade. Write \(n=\lceil h/2\rceil,\ z_T=q+c,\ z=\beta+z_T\). Both endpoints have \(F\)-valuation \(-h\). Changing \(\chi\) changes the logarithmic coefficients in \(K_E(\cdot,z)\) and \(K_H(\cdot,z_T)\) by the same embedded \(u\). For either \(M=E,H\) put \(a=z,z_T\) respectively, \(y=-u/a\), and let \(\phi\) denote the old product character there. Then \(v(y)\ge n\). By \eqref{calc:26} and the quadratic expansion of \(\log(1+y)\) in its proof,
\begin{equation}\label{calc:30}
\fitmath{.86\linewidth}{\frac{K_M\big(\phi\cdot((\chi'/\chi)\circ N_{M/F}),a\big)}
            {K_M(\phi,a)}
            =\phi(1+y)\psi_M(-ay),}
\end{equation}
since both sides equal \(\psi_M((\ell_\phi-a)y-a y^2/2)\). The approximation applies since \(v(y)\ge h/2>L-1\) throughout the bounded interval of \eqref{calc:22}.

At these units the fixed quartic and quadratic factors on \(E\) give exactly \(\psi_E(\beta y)\) and \(\psi_E(cy)\). For example \(N_{E/D}(1+y)-1\) has valuation at least \(n>s/8\), hence is an ordinary increment for the field character at \(\beta\). Its terms of degree two or higher have valuation at least \(2n\ge h>s/4\), so contribute nothing to that additive character. The identical argument for \(E/H\) uses \(2n\ge h>B_0/2\). On \(H\) itself the fixed core likewise gives \(\psi_H(cy)\).

It remains to calculate \(\chi(N_{M/F}(1+y))/\psi_M(qy)\). Both \(M/F\) are totally ramified and of even degree. All conjugates of \(y/\varpi_F^n\) have the same residue \(r\in k_F\). Thus the trace has grade \(\ge n+1\), and the full norm increment lies in the ordinary group of \(\chi\). All terms of degree at least three have grade \(>h\). Write \(e_2(y)\) for the second elementary function over \(F\). The remaining quotient is \(\psi_F(q e_2(y))\). For \(M=E\), the residue of \(\varpi_F^{-2n} e_2(y)\) is \(\binom82 r^2=0\); hence the quotient is one. For \(M=H\), \(q e_2(y)=qN_{H/F}y\) is integral, so its additive character has square one since \(2\OO_F\subset\pp_F\). In \eqref{calc:25} the latter quotient enters to the fourth power, so it too disappears. The norm endpoints of the correcting characters are fixed. This proves independence including the scalar label, with no evaluation on individual examples. The reference value at the fixed coefficients remains to be evaluated.
\end{proof}

\subsection{The quadratic form and unramified restriction}

\begin{lemma}[A quadratic-form expression for the absolute discrepancy]\label{calcs:D1.11}
In the remaining configurations of \eqref{calc:22} with
\(s>320(e+1)\), the arithmetic-to-compact discrepancy has the form
\begin{equation}\label{calc:31}
\fitmath{.86\linewidth}{\gamma_F(\mathcal B)\,\psi_F(A),}
\end{equation}
where \(\mathcal B\) is a difference of quadratic forms of equal
dimension and \(A\in F\) is an explicit trace sum. The absolute
comparison is equivalent to cancellation of the Hasse contribution
with this additive phase.
\end{lemma}
\begin{proof}
We compute \(\mathcal B\) and \(A\) from the field coefficients
alone, eliminating both correcting characters, the induction
constants and the scalar character in \eqref{calc:25}. We will
also obtain the determinant ratio \(N_{E/F}z\) modulo squares.

For \(M/F\) and \(a\in M^\times\), write \(Q_{M,a}(x)=\Tr_{M/F}(a x^2)/2\) on \(M\), and \(V_M(g)=Q_{M,g}-[M:F]Q_{F,g}\) for \(g\in F^\times\). The Weil index is taken with \(\psi_F\) and is multiplicative on differences. Let \(I=1\) for a dominating scalar with coefficient \(q\), and \(I=0,\ q=0\) for an odd test. Set \(a_D=\beta,\ a_H=c,\ z_T=c+q,\ z=\beta+z_T\), and
\(x_D=N_{E/D}z,\qquad x_H=N_{E/H}z/z_T^{4I}.\)
The following additive choices require only trace duality. For \(K=D,H\) put \(J_K=\pp_K^{(1-v_Ka_K)/2}\) and choose \(u_K\) satisfying
\begin{equation}\label{calc:32}
\fitmath{.86\linewidth}{\psi_K(u_K x)=\psi_K(a_Kx^2/2)
                          \quad (x\in J_K).}
\end{equation}
For a nonzero ground coefficient \(t\) of height \(k=-v_Ft\) use \(J_t=\pp_F^{\lfloor k/2\rfloor+1}\) in the same prescription to choose \(u_t\). Put \(u_0=0\). The quadratic expression is additive on these ideals since its polar exponent \(a xy\) is annihilated there. On the logarithmic lattice the character with coefficient \(a+u\) is ordinary at \(a\) on \(J\), by the expansion in \eqref{calc:26}. More explicitly an existing ordinary label supplies one solution of \eqref{calc:32}, and all others differ by \(J^\perp\). Adding an element of this annihilator to its logarithmic coefficient gives another deep character with the identical ordinary law, extendible to the field group. For \(D\) take the compact label first and apply the scalar
correction. For \(H\) take the arithmetic line first. Its induced
Swan conductor \(B_0>2j\) is odd, so its induction is irreducible.
Step~1 of Lemma~\ref{calcs:D1.6} then gives the compact label at
the same \(c\). Both corrections are trivial on the logarithmic
lattice. Thus every choice is realized by a matched pair on the
deep groups in question. For a dominating scalar choose \(u_q\)
by the ground prescription.

For each \(K\), first take the valuation factor specified in the dimension calculation below. Factor the remaining unit by the graded generators to obtain
\begin{equation*}
\fitmath{.987\linewidth}{x_K=g_K\,v_K'\prod_i(a_K+t_{Ki})^{m_{Ki}},\qquad
 g_K\in F^\times,\quad v_K'\in U_K^{\,2v_K(2)+1},\quad
 t_{Ki}\in F,\quad m_{Ki}\in\mathbb Z .}
\end{equation*}
This depth makes \(v_K'\) a square by Hensel's lemma and lies in the kernel of the correction. The earlier graded generation works to this depth: in degree four the two unit endpoints give all positive odd grades, their squares give grades \(2\bmod4\) below \(8e\), and multiples of four come from \(F\). In degree two the odd units are endpoints and the even grades come from \(F\). Indeed a unit of odd grade \(n<4e\) in \(D\) has square of
grade \(2n\), and squaring is bijective on leading residues.
Thus \(|-v_Ft_{Ki}+v(a_K)|\le2e\) for the required nonzero
probes, where \(v\) extends \(v_F\). They all fall within the logarithmic windows. Let \(\epsilon_{Ki}=1\) if \(t_{Ki}\) has greater depth than \(a_K\), and zero otherwise, including \(t_{Ki}=0\).

Assign weight $1$ to the triple $(E,z,u_D+u_H+u_q)$ and weight
$-4I$ to $(H,z_T,u_H+u_q)$. For each $K,i$, assign weight $-m_{Ki}$
to $(K,a_K+t_{Ki},u_K+u_{t_{Ki}})$ and weight
$[K:F]\epsilon_{Ki}m_{Ki}$ to $(F,t_{Ki},u_{t_{Ki}})$.
Omit zero-weight terms, and write $(M,a,u)$ for a triple and $b$ for its weight.
Then the quantities in \eqref{calc:31} are
\begin{equation}\label{calc:33}
\fitmath{.86\linewidth}{\begin{aligned}
 A&=-\tfrac12\sum b\,\Tr_{M/F}(u^2/a),\\
 \mathcal B&=\sum b\,Q_{M,a}-V_E(1)+4I V_H(1)
     +\sum_{K=D,H}\big((1+\sum_i m_{Ki})V_K(1)-V_K(g_K)\big).
\end{aligned}}
\end{equation}
To prove the formula, first write \(G_M(a,u)=\gamma_F(Q_{M,a})\psi_F(-\Tr_{M/F}(u^2/a)/2)\). This is just \eqref{calc:26}, since the underlying quadratic character on the additive group of \(M\) has the same Weil index after restriction of scalars. At a scalar endpoint \(a_K+t\), the already proved signed scalar comparison gives
\begin{equation}\label{calc:34}
\fitmath{.86\linewidth}{\mu_K(a_K+t)=\lambda_{K/F}\,
       \frac{G_K(a_K+t,u_K+u_t)}
            {G_F(t,u_t)^{[K:F]\epsilon}}.}
\end{equation}
Omit the denominator for a lower or zero endpoint. In fact the lower compact endpoint is the inverse field label times \(\psi_K(a_K+t)\); above the input depth its normalization by the \([K:F]\)-th power of the scalar standard factor supplies precisely the displayed denominator. The raw logarithmic offsets add under norm pullback. This evaluates the required generators independently of the scalar
probe chosen at that coefficient. In the other direction, when
constructing the quartic correction in Proposition~\ref{calcs:D1.55},
\eqref{calc:34} only prescribes values. Their compatibility there
is proved by the exact relations before one uses a matched pair.

Factoring both arguments in \eqref{calc:25} leaves
\(\lambda_{E/F}\lambda_{H/F}^{-4I}  \prod_K\Delta_{K/F}(g_K)^{-1}\lambda_{K/F}^{-\sum_i m_{Ki}}\)
times the product of the \(G_M(a,u)^b\) in the list. For the induction constants and permutation determinants one has
\begin{equation}\label{calc:35}
\fitmath{.86\linewidth}{\gamma_F(V_M(g))=\lambda_{M/F}^{-1}\Delta_{M/F}(g).}
\end{equation}
Here is a local check of the normalization. Take a ground scalar character of arbitrarily large height with ordinary coefficient \(t=g\varpi_F^{-2k}\). For the virtual permutation representation \(\Ind_{M/F}1-[M:F]\), local stability gives the ratio of twisted roots \(\Delta_{M/F}(t)^{-1}=\Delta_{M/F}(g)\). In residue characteristic two the truncated exponential of \cite[\S0.2]{DeligneHenniart} is exactly \(1+y\). Our ordinary coefficient \(t\) on grades strictly greater than half the height is therefore an allowed coefficient in their Lemma 4.7. Taking the height sufficiently large also puts every break of the virtual permutation representation below half that height. On the other hand induction and the quadratic Tate formula give this ratio as \(\lambda_{M/F}\gamma_F(V_M(t))\): both logarithmic offsets come from \(F\), their completed-square terms cancel by trace, and the endpoint characters cancel by norm. For this calculation \(M/F\) need not be totally ramified.
Use the raw conductor valuation
\(\nu_M=1-v_M(\mathfrak D_{M/F})/e(M/F)\).
At auxiliary height \(k_0\) take cutoff
\(R_0=\lceil k_0/2\rceil+C\), with \(C>|\nu_M|+e+2\) fixed.
The norm pullback is ordinary there, and the residual cutoff
\(k_0+\nu_M-R_0\) exceeds \(k_0/2-2C\). On that lattice the cubic
and offset errors in \eqref{calc:26} have positive valuation for
large \(k_0\). Thus the same Gaussian calculation applies. Since \(t/g\) is square, this proves \eqref{calc:35}. For the local stability input see \cite[Theorem~4.6 and Lemma~4.7]{DeligneHenniart}.

Apply \eqref{calc:35} at \(g\) and at one. This turns the whole constant into the Weil index of the last three terms of \eqref{calc:33} and proves \eqref{calc:31}. The preceding label-independence theorems show that the resulting product is independent of all the choices in \eqref{calc:32}. Independence of each endpoint factorization follows also directly from \eqref{calc:34}.

To see the dimension assertion, write every unit generator as a lower endpoint divided by \(a_K\), an upper endpoint divided by its ground coefficient, or a product of such units and ground units. Its net multiplicity of lower endpoints, counting zero as lower, is zero. If the odd quartic is deeper, start the two factorizations with \(\beta^2\) and the ground element \(N_{D/F}\beta\); the net lower counts on \(D,H\) are \(2,0\). If the odd test is deeper, start with \(N_{H/F}c\) and \(c^4\); they are \(0,4\). For a dominating scalar take \(N_{H/F}z_T\) on \(D\) and one on \(H\); both remaining factors are units. In each case \(8-8I-\sum_K[K:F]\sum_{\epsilon_{Ki}=0}m_{Ki}=0\). Every \(V_M(g)\) itself has dimension zero.

We use the determinant of the associated symmetric bilinear form. For a difference of equal dimensions its determinant means the ratio modulo squares. Writing \(d_M\) for the discriminant square class, \(\det Q_{M,a}=d_M N_{M/F}a\) and \(\det V_M(g)=d_M\). The terms \(V_M\) in \eqref{calc:33} cancel all \(d_M\) in the first sum. The ground factors \(t_{Ki}^{[K:F]}\) and \(g_K^{[K:F]}\) are squares, as are both norms of \(v_K'\). Consequently
\begin{equation*}
\fitmath{.987\linewidth}{\det\mathcal B\equiv
       \frac{N_{E/F}z}
       {(N_{H/F}z_T)^{4I}N_{D/F}x_D\,N_{H/F}x_H}
       \equiv N_{E/F}z \pmod{F^{\times2}} .}
\end{equation*}
In particular \(\mathcal B-(Q_{F,N_{E/F}z}-Q_{F,1})\) has dimension zero and trivial determinant. Its Weil index is a sign given by Hilbert symbols, by the one-dimensional Weil-index product formula after diagonalization. Thus \eqref{calc:31} isolates two parts: this Hasse invariant and the scalar factor \(\gamma_F(Q_{F,N_{E/F}z})\gamma_F(Q_{F,1})^{-1}\psi_F(A)\). Proving that their product is one for the whole family is the remaining absolute comparison. See \cite[Appendix~A, Theorem~A.4 and Lemma~A.7]{RangaRao}.
\end{proof}

\begin{lemma}[The discrepancy after unramified extension]\label{calcs:D1.12}
Under the high-conductor hypotheses of Lemma~\ref{calcs:D1.11}, the discrepancy has order dividing eight. The signed comparison holds after unramified extension of degree eight for every descended coefficient tuple and allowed label. This does not determine the original dyadic discrepancy.
\end{lemma}
\begin{proof}
Write \(\mathcal R_F\) for the discrepancy in \eqref{calc:31}.
We will also see that unramified degree four suffices if
\(F/\mathbf Q_2\) has even residue degree, and degree two suffices
if \(-1\) is a square in \(F\).

First the Weil index in \eqref{calc:31} has fourth power one: the rank-zero determinant calculation reduces it to a sign times the normalized one-dimensional index of \(N_{E/F}z\), whose square is \((N_{E/F}z,-1)_F\). In \eqref{calc:32}, \(2u\) is in the annihilator of \(J\), because \(\psi_M(a x^2)=1\) for all \(x\in J\). Therefore replacing every offset by \(3u\) preserves \eqref{calc:32}. The same factorization and the same trace forms in \eqref{calc:33} can be used, while \(A\) is replaced by \(9A\). Independence of the offset choices gives \(\psi_F(8A)=1\). This proves \(\mathcal R_F^8=1\).

If the residue degree is even there is \(r\in\OO_F\) with \(r^2+r=1\), by the two roots in the residue field and Hensel's lemma. Replace each \(u\) by \((1+2r)u\); it still satisfies \eqref{calc:32}, and \((1+2r)^2=5\). Thus \(\psi_F(4A)=1\) and \(\mathcal R_F^4=1\). If \(i^2=-1\) in \(F\), consider the tuple with all field and scalar coefficients negated, including the ground probes \(t_{Ki}\). Keep their multiplicities and absorb the signs from \(-a_K-t_{Ki}\) into the ground factors. Both \(-u\) and \(iu\) satisfy \eqref{calc:32} at the negated coefficients: the former follows by inversion and the latter by applying \eqref{calc:32} to \(ix\). These choices in the \emph{same} negated tuple give respectively \(-A\) and \(A\) with the same trace form. Hence \(\psi_F(2A)=1\); also \((N_{E/F}z,-1)_F=1\). This proves \(\mathcal R_F^2=1\) in that case.

Now let \(L/F\) be unramified of degree \(r=2^m\). The quartic normal closure still acts primitively after base change. Its group is \(A_4\) or \(S_4\), and any cyclic quotient of \(2\)-power order is trivial or the sign quotient of \(S_4\). The quadratic \(H\) stays ramified. All differents, normalized valuations, heights, ordinary lattices and the inequalities used in \eqref{calc:31} are preserved. All endpoint factorizations extend, including the ground factors. The same offsets are allowed: for \(M_L/M\) unramified and \(x\in J\OO_{M_L}\) one has
\begin{equation*}
\fitmath{.987\linewidth}{\psi_{M_L}(u x-a x^2/2)=
 \psi_M\!\left(u\Tr x-a(\Tr x)^2/2+
                    a e_{2,M_L/M}(x)\right)=1.}
\end{equation*}
Indeed \(\Tr x\in J\) and \(aJ^2\) is annihilated. Take \(\psi_L=\psi_F\circ\Tr_{L/F}\). It follows that the form in \eqref{calc:33} extends by scalars and that its additive phase over \(L\) is \(\psi_F(rA)\).

Diagonalize the two equal-dimensional ground forms and apply \eqref{calc:35} for \(L/F\) to each line. The induction constants cancel and give
\begin{equation*}
\fitmath{.987\linewidth}{\gamma_L(\mathcal B\otimes_F L)
       =\gamma_F(\mathcal B)^r\,\Delta_{L/F}(\det\mathcal B).}
\end{equation*}
The determinant character is unramified. Its argument \(N_{E/F}z\) has even valuation, namely \(-2s,-4B_0\), or \(-8h\) in the three possible depth orders, since \(E/F\) is totally ramified. Therefore
\begin{equation}\label{calc:36}
\fitmath{.86\linewidth}{\mathcal R_L=\mathcal R_F^{\,r}.}
\end{equation}
Applying the order bounds proves all the asserted absolute comparisons over the indicated extensions. The formula is valid with their arbitrary character labels by \eqref{calc:30} and the preceding label-independence proof. For a general original dyadic field the absolute comparison over \(L\) leaves the \(2\)-power root \(\mathcal R_F\) undetermined.
\end{proof}

\begin{lemma}[Cubic descent to quadratic trace towers]\label{calcs:D1.13}
The high-conductor absolute identity \eqref{calc:31} can be tested faithfully after one tame cubic extension. Over that extension all trace terms in \eqref{calc:33} are successive quadratic traces, reducing the comparison to cancellation of their diagonal Weil indices with the additive trace phase. The reduction does not itself prove that cancellation.
\end{lemma}
\begin{proof}
Let \(D^{\mathrm{nor}}\) be the normal closure, \(G=\Gal(D^{\mathrm{nor}}/F)\), and let \(P\) be a Sylow \(2\)-subgroup. Put \(T=(D^{\mathrm{nor}})^P\). Since \(G=A_4\) or \(S_4\), \([T:F]=3\); \(T\) is tame since \(P\) contains the normal wild inertia group \(V_4\). Over \(T\), \(D_T=DT\) is a totally ramified quartic field. Indeed the degree is preserved by coprimality, and \(e(D_T/F)\) is divisible by \(4e(T/F)\). If \(G=A_4\), \(D_T/T\) is biquadratic. If \(G=S_4\), its normal closure over \(T\) acts as the transitive Sylow group \(D_8\) on four letters; the orbits of its central involution give a quadratic intermediate field. In either case fix \(T\subset R\subset D_T\) with both degrees two. Also \(H_T=HT\) is quadratic and \(E_T=D_TH_T\) is quadratic over \(D_T\).

Write \(\psi_T=\psi_F\circ\Tr_{T/F}\), \(\mathcal B_T=\mathcal B\otimes_F T\). Apply \eqref{calc:35} after diagonalizing the same two equal-dimensional forms as in \eqref{calc:36}, this time for \(T/F\). The permutation discriminant \(\Delta_{T/F}\) is unramified: wild inertia fixes the three embeddings and the remaining inertia image has odd order. Since \(v_F(N_{E/F}z)\) is even, the result is
\begin{equation}\label{calc:37}
\fitmath{.86\linewidth}{\gamma_T(\mathcal B_T)\psi_T(A)=\mathcal R_F^{\,3}.}
\end{equation}
Since \(\mathcal R_F^8=1\), cubing the left side recovers
\(\mathcal R_F\). Thus the comparison holds over \(F\) if and only
if the left side equals one. The argument requires neither automorphic
base change nor a comparison theorem for \(D_T/T\).

The norms in \(x_D,x_H\), their endpoint factorizations, and the field traces in \(A\) extend unchanged by scalar extension. The selected offsets remain ordinary even if \(r=e(T/F)=3\). Over \(M_T/M\) the ramification index is \(r\) for \(M=F,D,H\). If the old integral coefficient height is \(l\), the new ordinary ideal has grade \(\lfloor rl/2\rfloor+1\). Tameness gives trace in grade \(\lceil(\lfloor rl/2\rfloor+1)/r\rceil=\lfloor l/2\rfloor+1\). Also \(a e_{2,M_T/M}(x)\) has positive valuation on the new ideal. Applying the trace identity used for \eqref{calc:36} proves \eqref{calc:32} there. The raw additive character on \(T\) still has conductor ideal \(\pp_T\) by the tame different.

For an explicit evaluation of every form in \eqref{calc:37}, let \(K=J(\sqrt d)\) be any step in these towers, \(b=b_0+b_1\sqrt d\ne0\). The quadratic trace at this step is
\begin{equation*}
\fitmath{.987\linewidth}{\Tr_{K/J}\big(b(x+y\sqrt d)^2/2\big)
     = b_0x^2+2d b_1xy+d b_0y^2 .}
\end{equation*}
When \(b_0\ne0\), completing the square gives diagonal entries \(b_0,\ d N_{K/J}(b)/b_0\). Thus in the convention of \eqref{calc:33} the resulting two coefficients for the next trace are \(2b_0,\ 2d N_{K/J}(b)/b_0\). When \(b_0=0\) the form is hyperbolic and remains so under further trace, by perfection of the trace pairing between its two isotropic summands. This gives a uniform quadratic-tower formula for \eqref{calc:37}, including trace-zero coefficients. The missing assertion is the cancellation of the product of these diagonal Weil indices with the additive trace phase for all allowed coefficient tuples.
\end{proof}

\subsection{Transfer of the Weil index and the Witt criterion}

\begin{lemma}[Weil-index transfer for an even-degree generator]\label{calcs:D1.14}
Let \(K=L[a]\) be separable of even degree in characteristic zero, let \(p\) be the monic minimal polynomial of \(a\), and put \(h=p'(a)\). For trace-compatible characters and normalized one-dimensional Weil indices \(W_M\),
\begin{equation}\label{calc:38}
\fitmath{.86\linewidth}{W_K(a+y)= (h,a+y)_K\,W_L(N_{K/L}(a+y))^{-1}}
\end{equation}
for every \(y\in L\) with \(a+y\ne0\). The identity persists after separable scalar extension, with products over field factors.
\end{lemma}
\begin{proof}
Write \(n=[K:L]=2m\) and
\(W_M(v)=\gamma_M(v)/\gamma_M(1)\), using the one-dimensional
Weil index of \(\psi_M(vx^2/2)\). After scalar extension
use the full \'etale algebra in the power basis, with \(h\)
still the derivative of the original polynomial. Only the
indices and symbols on this algebra are products over its
field factors. The individual factors may have odd degree.

Here is the underlying isometry. The linear functional \(v\mapsto\Tr_{K/L}(v/h)\) takes the coefficient of \(a^{n-1}\) in the power basis, by partial fractions. The trace form at \(1/h\) is hyperbolic: powers \(1,\ldots,a^{m-1}\) span a totally isotropic subspace of half the dimension. For the form at \((a+y)/h\), the powers \(1,\ldots,a^{m-2}\) are totally isotropic, and the vector \(a^{m-1}\) in their orthogonal complement has bilinear norm one. The initial trace Gram matrix has determinant \((-1)^{n(n-1)/2}=(-1)^m\), by its anti-triangular entries. After multiplication by \(a+y\), its determinant is \((-1)^m N(a+y)\). Splitting off \(m-1\) hyperbolic planes and the norm-one line leaves a line of square class \(-N(a+y)\). This also applies when \(m=1\), with the initial isotropic space zero. With the common factor \(1/2\) in the quadratic forms it gives
\begin{equation*}
\fitmath{.987\linewidth}{\gamma_K(1/h)=1,\qquad
        \gamma_K((a+y)/h)=\gamma_L(1)\gamma_L(-N(a+y))
                          =W_L(N(a+y))^{-1}.}
\end{equation*}
Since \(h\) and \(1/h\) differ by a square, \(W_K(h)=\gamma_K(1)^{-1}\). We use \(W_K(v)W_K(w)=(v,w)_K W_K(vw)\) and \(W_K(h)^2=(h,h)_K\) to obtain \eqref{calc:38}. These are the one-dimensional product identities in \cite[Appendix~A, Theorem~A.4 and Corollary~A.5(3)]{RangaRao}.
To check the sign with the present \(1/2\), suppose \(v\)
is nonsquare and set \(N=N_{M(\sqrt v)/M}\). The Gaussian
for \(wN/2\) has phase \(\gamma_M(w)/\gamma_M(wv)\).
Integrate first over \(v_M(Nx)\ge -j\) with \(j\) large.
The norm pushes additive measure to a positive constant
times additive measure on the norm subgroup, by multiplicative
Haar disintegration and \(|x|_{M(\sqrt v)}=|Nx|_M\).
Its indicator off zero is \((1+(v,t)_M)/2\).
The constant part integrates to zero, and changing
\(t\) to \(wt\) in the character part multiplies the
phase at \(w=1\) by \((v,w)_M\). The cutoff shift is
harmless since integration over a sufficiently small fixed
open subgroup of units kills every sufficiently large shell.
This gives the stated product rule, immediate for square \(v\).

There is also a form of \eqref{calc:38} for every \(X\in H^\times\) in the quadratic field \(H=F[c]\). Write \(h_H=p_c'(c)=c-\bar c,\ X=A+B c\), and \(r=N_{H/F}X\). Define \((B,r)_F=1\) in this formula if \(B=0\), in which case \(r=A^2\). Then
\begin{equation}\label{calc:39}
\fitmath{.86\linewidth}{W_H(X)=(h_H,X)_H\,(B,r)_F\,W_F(r)^{-1}.}
\end{equation}
For \(B\ne0\) apply \eqref{calc:38} to \(c+A/B\) and the product rule to the factor \(B\). The three resulting ground signs \((B,-1)_F,\ \Delta_{H/F}(B),\ (N_Hh_H,B)_F\) cancel since \(N_Hh_H\) has square class \(-\operatorname{disc}(H/F)\). Here \(W_H(B)=W_F(B)^2\Delta_{H/F}(B)\) follows from \eqref{calc:35}. If \(B=0\), the same last identity gives \(W_H(A)=(h_H,A)_H\), as required.

We apply this to \eqref{calc:31} over the original \(F\). Keep the factorizations, weights and valuation normalization of \eqref{calc:33}. Put
\begin{equation*}
\fitmath{.987\linewidth}{R_H=N_{E/H}z,\quad r=N_{E/F}z,\quad
 B=\frac{R_H-\bar R_H}{c-\bar c},\quad
 r_{Ki}=N_{K/F}(a_K+t_{Ki}).}
\end{equation*}
Then the entire homogeneous Weil-index factor in \eqref{calc:31} is
\begin{equation}\label{calc:40}
\fitmath{.86\linewidth}{{\displaystyle
 \gamma_F(\mathcal B)
    =(B,r)_F\,(-1,g_H)_F\; W_F(r)
       \prod_{K=D,H}\prod_i W_F(r_{Ki})^{m_{Ki}}
       \prod_{\epsilon_{Hi}=1}(-1,t_{Hi})_F^{m_{Hi}} .}}
\end{equation}
As in \eqref{calc:39} the first factor equals one when \(B=0\). All the indices and Hilbert symbols in this expression are on \(F\).

Indeed \(\lambda_{M/F}\gamma_M(x)=\gamma_F(1)^{[M:F]}W_M(x)\) by \eqref{calc:35}. The powers of \(\gamma_F(1)\) cancel by the dimension identity following \eqref{calc:34}, and \(W_H(z_T)^{4I}=1\). Apply \eqref{calc:38} with \(\beta\) over \(H\) to \(W_E(z)\), then \eqref{calc:39} to \(R_H\). The result is
\begin{equation*}
\fitmath{.987\linewidth}{W_E(z)=(p_\beta'(\beta),x_D)_D\,
          (h_H,x_H)_H\,(B,r)_F\,W_F(r).}
\end{equation*}
The fourth power \(z_T^{4I}\) has no effect on the quadratic symbol. On every scalar endpoint apply \eqref{calc:38} in degree four or two. The norm projection formula for the Hilbert symbol and the square \(v_K'\) cancel the derivative symbols against those at \(x_K\), leaving \((N_Kp_{a_K}'(a_K),g_K)_F/\Delta_{K/F}(g_K)\). This is one for \(D\) and \((-1,g_H)_F\) for \(H\) by the discriminant formula for the power basis. The upper ground endpoints contribute \(W_F(t_{Ki})^{[K:F]\epsilon_{Ki}m_{Ki}}\); the quartic powers are one and the quadratic powers give the last signs in \eqref{calc:40}. This proves the identity without diagonalizing a single quartic or octic trace matrix. Equation \eqref{calc:31} still requires cancellation with \(\psi_F(A)\); \eqref{calc:40} on its own does not evaluate that phase.
\end{proof}

\begin{lemma}[The fourth-power bound for the discrepancy]\label{calcs:D1.15}
For every dyadic ground field in the high-conductor discrepancy formula,
\begin{equation}\label{calc:41}
\fitmath{.86\linewidth}{\psi_F(4A)=1,\qquad \mathcal R_F^4=1.}
\end{equation}
Consequently the signed comparison holds over the unramified extension of degree four for descended coefficients and all allowed labels; the ground-field square remains the associated Hilbert sign times \(\psi_F(2A)\).
\end{lemma}
\begin{proof}
We use the critical point equations from the two norm
factorizations in \eqref{calc:31}.
In the list \eqref{calc:33}, index the independent offsets by \(i\). This includes \(D,H\), the dominating scalar if present, and each nonzero scalar probe in an endpoint factorization. A repeated ground coefficient can use independent offset choices at its different occurrences by \eqref{calc:34}. Write \(K_i,a_i,u_i,J_i\) for its field, coefficient, offset and ideal. For a row \(\alpha\) of \eqref{calc:33}, let \(M_\alpha,z_\alpha,b_\alpha\) be its field, nonzero coefficient and signed weight. Its offset is the sum of the participating \(u_i\), embedded in \(M_\alpha\). For tuples \(v,w\) of offsets define the \(F\)-bilinear pairing
\begin{equation*}
\fitmath{.987\linewidth}{P(v,w)=\sum_\alpha b_\alpha\,
       \Tr_{M_\alpha/F}
       \left(\frac{(\sum_{i\in\alpha}v_i)(\sum_{i\in\alpha}w_i)}
                        {z_\alpha}\right).}
\end{equation*}
Then \(A=-P(u,u)/2\). Put \(L_i=J_i^\perp\) for the raw additive pairing. Equation \eqref{calc:32} shows that \(\delta_i=2u_i\in L_i\), because \(\psi_{K_i}(a_i x^2)=1\) on \(J_i\). Moreover \(\psi_F(P(v,w))=1\) on \(L=\bigoplus_i L_i\): polarize the already proved constancy of \(\psi_F(A)\) under the changes \(u\mapsto u+v,u+w,u+v+w\). Thus all off-diagonal terms disappear in \(\psi_F(-P(\delta,\delta)/2)=\psi_F(4A)\).

For an individual variable set
\begin{equation*}
\fitmath{.987\linewidth}{T_i=a_i\sum_{\alpha\ni i} b_\alpha
              \Tr_{M_\alpha/K_i}(1/z_\alpha).}
\end{equation*}
We claim \(v_{K_i}(T_i)>0\) and \(T_i\delta_i/a_i\in J_i\), with \(T_i=0\) allowed. For \(D\) or \(H\), this is the logarithmic derivative \(a_i\Phi_i'(a_i)/\Phi_i(a_i)\) of its norm polynomial divided by the scalar endpoint factors. For \(H\) use the additional factor \((X+q)^{-4I}\) in \(\Phi_H\). By construction \(\Phi_i(a_i)\in F^\times U_{K_i}^{2v_{K_i}(2)+1}\). The interpolation estimate proved with \eqref{calc:29} gives \(v_{K_i}(T_i)\ge w_i\), where \(w_D=w,\ w_H=j\) here denote the wild differents of \(D/F,H/F\). All conjugate shifts in these rational functions have depths different from \(a_i\), so the same integral Taylor-series argument applies also to \((X+q)^{-4I}\). With \(m_i=(1-v_{K_i}a_i)/2\), raw duality gives \(v_{K_i}(\delta_i/a_i)\ge m_i-w_i\). This proves both assertions.

For a ground probe \(t\) in an endpoint \(a+t\), its \(T_i\) is an integral multiple of either \(-\Tr_{K/F}(t/(a+t))\) below the input depth or \(\Tr_{K/F}(a/(a+t))\) above it. Both have strictly positive valuation. For a dominating ground scalar the expression is \(q\Tr_{E/F}(1/z)-4q\Tr_{H/F}(1/z_T)\). The constant terms of the traces of \(q/z\) and \(q/z_T\) cancel, and their increments have positive valuation. For a ground coefficient of height \(k\), \(v_F(\delta_i/a_i)\ge\lceil k/2\rceil\), so in both applications multiplication by \(T_i\) puts it in \(J_i=\pp_F^{\lfloor k/2\rfloor+1}\).

The diagonal phase at \(i\), up to inversion, is \(\psi_{K_i}(\delta_i^2 T_i/(2a_i))\). Set \(b_i=\delta_i/a_i\). Applying \eqref{calc:32} to \(x=b_i T_i\) gives
\begin{equation*}
\fitmath{.987\linewidth}{\psi_{K_i}\big(a_i b_i^2 T_i/2\big)
             =\psi_{K_i}\big(a_i b_i^2 T_i^2/2\big).}
\end{equation*}
The same identity holds with \(T_i^{2^n}\) for every \(n\), because \(b_iT_i^{2^n}\in J_i\). These powers tend to zero, so the value is one. This proves the first equality of \eqref{calc:41}. The normalized one-dimensional Weil indices in \eqref{calc:40} have fourth power one, and its Hilbert factors are signs. This proves the second equality and the stated unramified comparison by \eqref{calc:36}. In particular the square of the original discrepancy is now the sign \((N_{E/F}z,-1)_F\psi_F(2A)\).
\end{proof}

\begin{lemma}[Absorption of the additive phase into a quadratic form]\label{calcs:D1.16}
Throughout the high-conductor range, the additive phase is the inverse of an explicit homogeneous Weil index over the ground field. Thus the remaining discrepancy is the Weil index of the virtual quadratic form \(\mathcal B-C+C_0\). Self-duality evaluates the additive phase but does not assert that this virtual form has trivial Weil index.
\end{lemma}
\begin{proof}
We construct \(C\) and \(C_0\) over \(F\) without choosing
characteristic lifts.

We use the variables, rows and pairing \(P\) from \eqref{calc:41}. On \(V=\bigoplus_i K_i\) set \(\langle x,y\rangle=\sum_i\Tr_{K_i/F}(x_i y_i)\). Let \(M_a\) multiply the \(i\)-th coordinate by \(a_i\), and define the symmetric operator \(S\) by \(P(y,y')=\langle Sy,y'\rangle\). On \(V\oplus V\) define the quadratic form
\begin{equation*}
\fitmath{.987\linewidth}{C(x,y)=\tfrac12\langle M_a x,x\rangle+\langle x,y\rangle
                                      +\tfrac12 P(y,y).}
\end{equation*}
Write \(C_0\) for the same form with \(P=0\), which is hyperbolic by a change of the \(y\)-coordinate. Then
\begin{equation}\label{calc:42}
\fitmath{.86\linewidth}{\psi_F(A)=\gamma_F(C)^{-1},\qquad
       \mathcal R_F=\gamma_F(\mathcal B-C+C_0),\qquad
       \mathcal R_F^2=\left(\frac{N_{E/F}z}{\det_F(1-SM_a)},-1\right)_F .}
\end{equation}
Both forms in the resulting virtual difference have the same total dimension. The final formula also implies \eqref{calc:41}.

\proofstep{1}{The lattice hypotheses}\hypertarget{self-dual-absorption}{}
Write \(J=\bigoplus J_i,\ L=\bigoplus J_i^\perp\), exact duals for
the trace pairing and the indicated character. The first identity
in \eqref{calc:42} uses only the following data.
The offsets satisfy \eqref{calc:32}, the phase
\(\psi_F(-P(u,u)/2)\) is constant on \(u+L\), and \(SM_a\)
is strictly contracting. In particular this calculation can be
applied to a formal list of scalar endpoints as soon as those
three facts have been checked for that list. No dimension count
or existence of a correcting character is needed for it.

By polarizing \eqref{calc:32} we get \(M_aJ\subset L\).
Taking the second difference of the constant phase at
\(u,u+y,u+y',u+y+y'\), for \(y,y'\in L\), gives
\(\psi_F(P(y,y'))=1\). Thus \(SL\subset J\).
For the present list constancy follows from \eqref{calc:33}.
We verify contraction. Its diagonal block at each variable is multiplication by \(T_i\), of positive valuation by the proof of \eqref{calc:41}. Give coordinate \(K_i\) the valuation \(v(x_i)-d_i/2\), where \(v\) extends \(v_F\) and \(d_i=-v(a_i)\). For \(i\ne j\) a row containing both contributes
\begin{equation*}
\fitmath{.987\linewidth}{b_\alpha\,\Tr_{M_\alpha/K_i}
                         (a_j x_j/z_\alpha)}
\end{equation*}
to the \(i\)-coordinate, using the embedding of \(K_j\) in the row. The trace and the integer weight do not decrease valuation. The increase in weighted valuation is at least \(-v(z_\alpha)-(d_i+d_j)/2\). The depth of \(z_\alpha\) is the largest participating depth, with no cancellation. In each row involving two or three distinct variables these depths are distinct: the odd quartic has quarter-integral depth of odd numerator, the odd quadratic has nonintegral half-integral depth, and each ground coefficient has integral depth. Thus the increase is strictly positive. There are finitely many blocks, so successive powers tend to zero uniformly on a bounded lattice. Since \(SM_a J\subset J\), \(1-SM_a\) is an automorphism of \(J\) by its geometric series.

\proofstep{2}{The self-dual lattice and the sign}
The polar form of \(C\), as a map from \(J\oplus L\) to its trace-dual \(L\oplus J\), is \((x,y)\mapsto(M_a x+y,x+Sy)\). Given a target \((l,j)\), solve \((1-SM_a)x=j-Sl\) in \(J\), then \(y=l-M_a x\) in \(L\). Hence \(J\oplus L\) is self-dual for the polar form of \(C\). For a choice \(u=(u_i)\) in \eqref{calc:32} translate the Gaussian by \((0,u)\). Its character on this lattice is
\begin{equation*}
\fitmath{.987\linewidth}{\psi_F\big(C(x,y)-\langle x,u\rangle-P(y,u)\big)=1 .}
\end{equation*}
The \(x\)-identity is exactly \eqref{calc:32} on its individual coordinates. The mixed pairing has trivial phase by duality. For the \(y\)-identity, the offset \(u-y\) is another allowed choice, so \eqref{calc:33} and offset independence give \(\psi_F(P(y,y)/2-P(y,u))=1\). Averaging the translated Gaussian over its self-dual lattice kills every other coset and gives normalized phase one. Completing its square yields \(\gamma_F(C)\psi_F(-P(u,u)/2)=1\), proving the first two identities of \eqref{calc:42}.

Relative to \(C_0\), the determinant of the polar form is \(\det_F(1-SM_a)\), by the same block elimination. This is a unit congruent to one modulo the maximal ideal, since the operator is strictly contracting. The determinant ratio of \(\mathcal B\) was \(N_{E/F}z\) modulo squares. For a dimension-zero virtual quadratic form of determinant ratio \(d\), its Weil index squared is \((d,-1)_F\), by the one-dimensional product formula. This proves the last identity. The remaining task in this form is to compute the Witt invariant of \(\mathcal B-C+C_0\). Self-duality evaluated the full additive part; it does not assert that the new virtual form has trivial Weil index.
\end{proof}

\begin{proposition}[The Witt criterion on a common scalar orbit]\label{calcs:D1.17}
Let \(U=\mathcal B-C+C_0\) for the given ordinary coefficients
in the high-conductor range. Then \(\mathcal R_F(g\beta,gc,gq)=1\)
for every common scaling \(g\in F^\times\) that keeps the heights
in this range if and only if \([U]=0\) in \(W(F)\). The class
is independent of the auxiliary endpoint factorizations. The
scaling law permits square normalization of the coefficients.
\end{proposition}
\begin{proof}
Write \(\delta=N_{E/F}z/\det_F(1-SM_a)\) modulo squares.
Scale the ordinary coefficients \(\beta,c,q\) and the scalar
probes by the same \(g\in F^\times\). Whenever both the original
and scaled heights lie in the high range, we have
\begin{equation}\label{calc:43}
\fitmath{.86\linewidth}{\mathcal R_F(g\beta,gc,gq)=(g,\delta)_F\,\mathcal R_F(\beta,c,q).}
\end{equation}
In particular square scaling preserves the absolute discrepancy.

\proofstep{1}{Scaling the virtual form}\hypertarget{witt-common-scale}{}
In fact the class \(U\) is multiplied by \(\langle g\rangle\).
The row forms in \eqref{calc:33} scale by \(g\), and so do \(C,C_0\)
up to isometry. Indeed \(M_a\) scales by \(g\), \(S\) by \(g^{-1}\),
and replacing \(y\) by \(gy\) in the new form gives the old form
multiplied by \(g\).

For the constant part of \eqref{calc:33} put
\[
 T_M=V_M(1),\quad r_K=\sum_i m_{Ki},\quad
 D_0=-T_E+4I T_H+\sum_{K=D,H}\big((1+r_K)T_K-V_K(g_K)\big).
\]
This virtual form has dimension zero. Its determinant ratio is
\(\prod_K d_K^{r_K}\), since \(d_E=d_D^2d_H^4\) is square and
each \(V_K(g_K)\) has determinant ratio \(d_K\).
The depths shift by the same integer, leaving all gaps fixed.
The two norms \(x_D,x_H\) scale by \(g^{n_D},g^{n_H}\) with
\(n_D=2,\ n_H=4-4I\). Hence \(g_K\) is replaced by
\(g^{n_K-r_K}g_K\). This leaves the determinant ratio unchanged
and, by \eqref{calc:35}, multiplies the index of \(D_0\) by
\[
 \prod_K\Delta_{K/F}(g)^{n_K-r_K}
       =(g,\det D_0)_F .
\]
This is exactly the change for \(\langle g\rangle D_0\), by the
one-dimensional product law in virtual dimension zero. Equal
dimension, determinant and index give equality in the Witt group
by the local argument below. The scaling calculation for the
constant part uses only the even exponents \(n_K\). It applies
also to a list with other lower counts. For the present list
\(U\) itself has virtual dimension zero and determinant ratio
\(\delta\), proving \eqref{calc:43}.

\proofstep{2}{Detection by all square classes}
Every square class of \(g\) has representatives of arbitrarily negative valuation. They keep both sets of data in the proved range: an odd coefficient on the quartic admits compact labels by extension of its ordinary character, and at the resulting quadratic heights \(B_0'\ge4j+1\) one can take a character of \(H^\times\) ordinary at \(gc\) on its true midpoint. This exists by the raw trace conductor, has Swan \(B_0'-j\), and gives an irreducible induction of odd Swan \(B_0'\) since a reducible induction beyond \(2j\) has even Swan. The common-field rank-two result makes \(gc\) an admissible compact coefficient as well. For a dominating scalar choose any ordinary character at \(gq\). Thus all square classes legitimately occur in \eqref{calc:43}.

If the family identity holds on this orbit, its value at \(g=1\) and \eqref{calc:43} give \((g,\delta)_F=1\) for every \(g\). Nondegeneracy of the local Hilbert pairing gives \(\delta=1\) modulo squares. The positive and negative forms representing \(U\) then have the same dimension and determinant. As \(\gamma_F(U)=1\), they also have the same Hasse invariant by diagonalization and the one-dimensional index formula \cite[Appendix~A, Theorem~A.4, Definition~A.6 and Lemma~A.7]{RangaRao}. Classification of quadratic forms over a nonarchimedean local field of characteristic zero makes them isometric \cite[Theorem~63:20]{OMeara}.

Here one can also see the implication directly. Use the
coefficient convention \(ax^2/2\) throughout. In dimension two
write the coefficient forms as \(a\langle1,-v\rangle\) and
\(b\langle1,-v\rangle\) by equality of determinants. By the
norm Gaussian in Lemma~\ref{calcs:D1.14}, equality of indices
says \((v,b/a)_F=1\), giving an isometry by multiplication
in the norm algebra. In dimension at least three each form
represents more than half the nonzero square classes. Indeed
a binary subform represents them all or represents a coset of
an index-two norm group. If a third orthogonal line added no
classes, divide by its coefficient. The coset becomes the norm
group and addition of \(1\) preserves it whenever the sum is
nonzero. This would make the group with zero closed under addition.
It contains all squares and also \(-1\), since
\(-1=6+(1-8)\) and \(1-8\) is a square in \(\mathbf Q_2\).
Every element is a difference of squares, a contradiction.
The two forms therefore represent a common nonzero value.
Splitting off this line preserves equality of determinants
and indices, giving induction down to the binary or unary case.

Conversely \([U]=0\) implies \(\delta=1\) and \(\mathcal R_F=1\), so \eqref{calc:43} proves all the scalings. The same reasoning applied to two factorizations, whose genuine factor ratios agree at every scaling, proves that they give the identical Witt class. The classification input is purely local.

The field expressions themselves can be normalized to bounded valuation without imposing any correspondence at the normalized height. By a common square factor take the negative \(F\)-valuation of \(\beta\) into \([0,2)\). All relative depths, rational factorizations and weights transport, \(SM_a\) stays the same, and \eqref{calc:40} and \eqref{calc:42} have unchanged indices. Applying the same argument to all square classes gives the unchanged Witt class for this square normalization. This is an algebraic normalization of the remaining identity. A proof that the two forms are isometric for the normalized coefficients would settle every high conductor on the orbit.
\end{proof}

\begin{lemma}[Norm-coefficient models for the two comparison forms]\label{calcs:D1.18}
After the prescribed quadratic-field normalization, the two forms in the Witt comparison are quadratic coefficients of products of field norms on the same ground-field space. The normalization preserves the discrepancy and attaches each row to its deepest input, so the remaining problem is their ground-field isometry.
\end{lemma}
\begin{proof}
We normalize the criterion of Proposition~\ref{calcs:D1.17} to ask whether two quadratic forms on the same \(F\)-space are isometric. Both are given by the degree-two coefficient of a product of field norms. In the second form a row is attached only to its deepest input.

First normalize the quadratic-field factorization in \eqref{calc:33}. Write \(k_H=\sum_{\epsilon_{Hi}=0}m_{Hi}\), equal to \(4\) when the odd test is deepest and \(0\) otherwise. Put \(r_H^0=N_{D/F}\beta\) when the odd quartic is deepest, and \(r_H^0=1\) otherwise. Then \(x_H/(r_H^0c^{k_H})\in U_H^1\), by factoring the deepest coefficient out of the norm. Every principal unit of \(H\) is a product of at most four
normalized lower scalar endpoints \(1+t/c\) or their inverses,
with equality in \(H^\times\) before truncation. This includes the units coming from \(F\).

In fact put \(w=1/c\). The two coordinates in the basis \(1,w\) have opposite valuation parities. A principal unit is \(A(1+B w)\), with \(A\in U_F^1\) and \(B w\) of positive grade or zero. Omit \(A\) if it equals one. To obtain \(A=1+u\) with
\(u\ne0,\ v_Fu\ge1\), take \(t,v\in F\) with \(-N(w)tv=u\), \(v_H(tw)=1\); then \(v_H(vw)=2v_Fu-1>0\). The quadratic equation for \(w\) gives
\begin{equation*}
\fitmath{.987\linewidth}{(1+tw)(1+vw)=(1+u)(1+t'w),\qquad
                 t'=(t+v+\Tr(w)tv)/(1+u).}
\end{equation*}
The last factor is also principal. Factors of grade at least \(4e+1\) may be omitted, and \(A\) itself may be omitted at that grade. In particular the exact factorization can be used if no
bound on the heights is needed. Every retained scalar endpoint has height within \(2e\) of the quadratic depth, as required for \eqref{calc:33}. With this factorization there are no upper \(H\)-probes, and its ground factor is exactly \(g_H=r_H^0\).

Make one row \(e\) of field \(M_e\) for each copy of a nonzero weight \(b_\alpha\) in \eqref{calc:33}, with sign \(\sigma_e=\sgn(b_\alpha)\). Keep the same independent input variables that supplied that row's offset. On \(W=\bigoplus_e M_e\), for \(x=(x_e)\), define the two formal products over \(K_i\)
\begin{equation*}
\fitmath{.987\linewidth}{F_i(t)=\prod_{e\ni i}N_{M_e/K_i}(1+t x_e)^{\sigma_e},\qquad
 F_i^0(t)=\prod_{d(e)=i}N_{M_e/K_i}(1+t x_e)^{\sigma_e}.}
\end{equation*}
Here \(d(e)\) is the unique deepest input of row \(e\), and \([t^2]\) means the coefficient at zero; inverses have constant term one. Define
\begin{equation*}
\fitmath{.987\linewidth}{H(x)=-\sum_i\Tr_{K_i/F}\!\big(a_i[t^2]F_i(t)\big),
 \qquad H_0(x)=-\sum_i\Tr_{K_i/F}\!\big(a_i[t^2]F_i^0(t)\big).}
\end{equation*}
In this section \(H(x),H_0(x)\) denote quadratic forms, and \(H/F\) without an argument still denotes the test field. Then
\begin{equation}\label{calc:45}
\fitmath{.86\linewidth}{[U]=[H]-[H_0]\ \text{in }W(F).}
\end{equation}
In particular their ordinary isometry is necessary and sufficient for the entire scaling orbit. None of the quadratic polynomials defining these forms requires division by two.

Here is the linear algebra. Write \(A_0(v)=\langle M_a v,v\rangle/2\) on \(V\), \(Z(x)=\sum_e\sigma_e Q_{M_e,z_e}(x_e)\), and \(R_i(x)=[t]F_i(t)\). The elementary identity \(2[t^2]F_i=R_i(x)^2-\sum_{e\ni i}\sigma_e\Tr_{M_e/K_i}x_e^2\) gives \(H(x)=Z(x)-A_0(Rx)\). Complete the square in either variable of
\(A_0(v)-\langle M_a v,Rx\rangle+ Z(x).\)
Eliminating \(v\) gives \(A_0\perp H\).
For the other elimination, the trace adjoint of the first
coefficient \(R\) has \(e\)-component
\(\sigma_e\sum_{i\in e}a_iv_i\) when evaluated on \(M_av\).
Thus one translates \(x_e\) by
\(\sum_{i\in e}a_i v_i/z_e\). The subtracted squares sum to
\(P(M_av,M_av)/2\), including the signs of the rows.
Eliminating \(x\) therefore gives \(Z\perp A_1\), where \(A_1(v)=A_0(v)-P(M_a v,M_a v)/2\). Also \(C\simeq A_0\perp(-A_1)\) by completing the square in \eqref{calc:42}. All forms are regular by the contraction there. Consequently \([Z]-[C]+[C_0]=[H]\).

For the dominant rows alone let \(Z_0(x)=\sum_e\sigma_e Q_{M_e,a_{d(e)}}(x_e)\). At each input \(i\) the sum \(\sum_{d(e)=i}\sigma_e[M_e:K_i]\) is zero. For \(D,H\) these are exactly the fixed lower multiplicities \(2,0\), \(0,4\), or \(0,0\) cancelled by the joint and scalar-leading rows. For each upper ground probe its copies from the endpoint field cancel its ground copies; at a dominating scalar the corresponding counts are \(8-4\cdot2\). The pairing \(P\) for this restricted incidence is therefore zero, and the same square completion gives \([H_0]=[Z_0]\).

It remains to include the constant forms \(\mathcal B-Z\) in \eqref{calc:33}. The dimension-zero class \(Z_0+(\mathcal B-Z)\), interpreting signed sums virtually, has square determinant: its field discriminants cancel as in \eqref{calc:33}, the dominant joint norm is a square, and the remaining nonground norm arguments occur with even lower multiplicity. Its Weil index is also one. For clarity set \(\ell_K=g_K\prod_{\epsilon_{Ki}=1}t_{Ki}^{m_{Ki}}\). An upper ground endpoint contributes \(\Delta_{K/F}(t_{Ki})\) after \eqref{calc:35}, a lower one gives \(W_K(a_K)\), and all absolute ground constants cancel by dimension. If the quartic is deepest, \(W_E(\beta)=\kappa_H(N_D\beta)W_D(\beta)^2\), from \eqref{calc:35} over \(D\). If the odd test is deepest, \(W_E(c)=\Delta_D(N_H c)W_H(c)^4\). For a dominating scalar \(W_E(q)=1\), since \(E=D\otimes_F H\) has square discriminant and \(W_F(q)^8=1\). In the three regimes the \(D\)-discriminant on \(\ell_D\) thus cancels: it is unramified, and \(\ell_D\) is respectively a unit, of the valuation of \(N_Hc\), or of even valuation. Thus before the quadratic-field normalization the index of the
constant class is exactly \(\kappa_H(\ell_H/r_H^0)\).
The chosen lower endpoints give \(\ell_H=r_H^0\), so this sign is one. The determinant and index therefore give Witt class zero by the local classification. This proves \eqref{calc:45}.
\end{proof}

\section{Norm forms and quadratic transfer}\label{sec:group-D1.19}\runningguide{Part \thepart\quad\S\thesection\qquad Norm forms and quadratic transfer}

We compare the two quadratic forms over a splitting field and
then over the ground field. The determinant and the Hasse invariant
are computed from the same pencil of norm forms.

\subsection{Isometry and the determinant}

\begin{lemma}[Isometry over the splitting field]\label{calcs:D1.19}
For every allowed coefficient tuple, the two norm-coefficient forms are isometric over \(D^{\mathrm{nor}}H\). One can choose the isometry to preserve the depth filtration and induce the identity on its associated graded space. This constrains the possible obstruction to descent but does not establish the ground-field isometry.
\end{lemma}
\begin{proof}
Let \(L=D^{\mathrm{nor}}H\), with \(H/F\) the ramified quadratic
test field. A filtration-preserving isometry of the forms in
\eqref{calc:45} over \(L\) will imply that the determinant
obstruction over \(F\) satisfies
\begin{equation}\label{calc:46}
\fitmath{.86\linewidth}{\delta=\frac{N_{E/F}z}{\det_F(1-SM_a)}
       \ \in\ \langle d_D,d_H\rangle
             \ \subset F^\times/F^{\times2},}
\end{equation}
where \(d_D,d_H\) are the discriminant square classes. The first is unramified or trivial. In particular, if the quadratic discriminant has odd valuation, only \(1,d_D\) remain possible. If also the quartic normal closure has group \(A_4\), the determinant obstruction is trivial in that entire family.

Over \(L\), index the inputs and the row variables of \eqref{calc:45} by their embeddings. For each input \(i\), let \(B_i\) be the rows in which that particular embedded input is deepest. In its block the dominant form is \(a_i q_i\), with
\begin{equation*}
\fitmath{.987\linewidth}{q_i(X)=-[t^2]\prod_{e\in B_i}(1+tX_e)^{\sigma_e},\qquad
 \operatorname{Gram}(q_i)=\diag(\sigma_e)-\sigma\sigma^{\mathsf T}.}
\end{equation*}
This is the Gram matrix of the polar form, with \(\sigma=(\sigma_e)\). The number of positive and negative occurrences in each block is equal by the per-input cancellation in \eqref{calc:45}. By the determinant lemma the integral Gram matrix is unimodular, of determinant \(\prod_e\sigma_e\). Also \(q_i\) itself has integral polynomial coefficients, even in residue characteristic two. In fact it is split: pair its positive and negative variables and set the partners equal. The product becomes one on a subspace of half the dimension.

Give a row \(e\) weight \(d_e/2=-v(a_{d(e)})/2\), with \(v\) extending \(v_F\); the coordinate filtration uses \(v(X_e)-d_e/2\). Say a quadratic coefficient of \(X_eX_f\) has order \(\rho\) when its valuation plus \((d_e+d_f)/2\) is \(\rho\). Every coefficient of the difference \(H-H_0\) has strictly positive order. Indeed a term at input \(i\) which differs from its dominant contribution uses at least one row in which \(i\) is shallower. Its coefficient is an integer times \(a_i\), and \(d_e,d_f\ge -v(a_i)\), with one strict inequality. This includes diagonal terms since the products of norms give integral coefficients before multiplication by \(a_i\).

For completeness the isometry follows by successive changes of coordinates with no division by two. Suppose the current error polynomial has all coefficients of order at least \(\rho>0\). Lift its polynomial coefficients to a bilinear matrix \(B\), putting each mixed coefficient in just one oriented entry. If \(G_0\) is the polar matrix of the dominant form, \(A=G_0^{-1}B\) increases the coordinate filtration by at least \(\rho\): the inverse in a block is \(a_i^{-1}\) times an integral matrix. One has \(X^{\mathsf T}G_0 A X=X^{\mathsf T}B X\). Substitution by \(1+A\) therefore realizes the entire specified error except for the new quadratic term \(H_0(AX)\), of order at least \(2\rho\). At each later stage use the current polar matrix and current quadratic form. A filtration-preserving change with identity leading map preserves the same inverse-matrix bounds and nonnegative coefficient orders. The correction orders double, so the changes converge over the complete field \(L\) to the asserted isometry. Choosing an ordering of split coordinates here supplies a bilinear lift; its equivariance under wild Galois elements over \(F\) is a separate issue.

In particular \(\delta\) becomes square in \(L\). Since \(H\) is disjoint from the quartic normal closure, \(\Gal(L/F)=G\times C_2\), with \(G=A_4\) or \(S_4\). The quadratic characters of this group are generated by the test character and the sign of the quartic permutation: \(A_4\) has no quadratic quotient, and \(S_4\) has just its sign quotient. Kummer theory now gives \eqref{calc:46}. Finally \(v_F(N_{E/F}z)\) is even and \(\det_F(1-SM_a)\) is a unit by strict contraction. This excludes the two odd-valuation classes if \(v_F(d_H)\) is odd. To descend the isometry one must compare the determinant square classes and the Hasse invariants over \(F\). We separate these two questions in Lemmas~\ref{calcs:D1.20} and~\ref{calcs:D1.21}.
\end{proof}

\begin{lemma}[Equality of determinant square classes]\label{calcs:D1.20}
The two norm-coefficient forms have the same determinant square class over the ground field. Hence the discrepancy is a sign, unchanged by simultaneous admissible scaling of the ordinary coefficients. Their relative Witt class lies in \(I^2(F)\); its Hasse invariant remains to be evaluated.
\end{lemma}
\begin{proof}
In the full range of \eqref{calc:45}, the forms \(H,H_0\) have the same determinant square class over \(F\). In particular
\begin{equation}\label{calc:47}
\fitmath{.86\linewidth}{\frac{N_{E/F}z}{\det_F(1-SM_a)}\in F^{\times2},\qquad
  \mathcal R_F\in\{1,-1\},\qquad
  \mathcal R_F(g\beta,gc,gq)=\mathcal R_F(\beta,c,q) .}
\end{equation}
The last equality applies whenever both sets of coefficients are in the high range, with probes scaled as in \eqref{calc:43}. For coefficients from \(F\), every permitted choice of labels after unramified quadratic extension gives signed agreement by \eqref{calc:36}.

To prove the determinant assertion, join the two forms by the polynomial family \(Q_T=H_0+T(H-H_0)\). Its determinant ratio \(D(T)=\det(\operatorname{pol}Q_T)/\det(\operatorname{pol}H_0)\) belongs to \(F[T]\) and \(D(0)=1\). Work over the splitting field \(L\) used in \eqref{calc:46}, but retain the indeterminate. The ring \(L\langle T\rangle\) of power series whose coefficients tend to zero is complete for the Gauss norm. Multiplication by \(T\) preserves that norm. Therefore the weighted estimates in the isometry proof of \eqref{calc:46} apply word for word over this ring: the initial error still has strictly positive order, and orienting the mixed coefficients of a polynomial in the row variables preserves the bounds on their coefficients in \(L\langle T\rangle\). At each step the near-identity coordinate change is invertible by the convergent geometric series with respect to the weighted norm. The new error order at least doubles. All corrections specialize to zero at \(T=0\), since the initial error does and every later error is quadratic in the preceding correction. Their product converges to \(P(T)\) with
\begin{equation*}
\fitmath{.987\linewidth}{P(T)^* H_0=Q_T,\qquad P(0)=1,\qquad
    f(T)=\det P(T)\in L\langle T\rangle,\quad f(T)^2=D(T).}
\end{equation*}
Although the ordering of the split coordinates was chosen over \(L\), the square root with constant term one is unique in the domain \(L\langle T\rangle\). For every \(\sigma\in\Gal(L/F)\), the series \(\sigma f\) has that same square and constant term. It follows coefficientwise that \(f\in F\langle T\rangle\). Evaluation at \(T=1\) gives a ground-field square root of \(D(1)\). Equation \eqref{calc:45} identifies its square class with \(\delta\), proving the first assertion. Equations \eqref{calc:42} and \eqref{calc:43} give the other two.

It follows from the classification of regular quadratic forms over a nonarchimedean local field of characteristic zero that at each tuple the sole remaining invariant is the relative Hasse invariant of \(H\) and \(H_0\). Indeed their dimensions and determinant square classes agree, so the Weil-index ratio is precisely the quotient of their Hasse signs, independently of the additive character. Equivalently \([H]-[H_0]\) lies in \(I^2(F)\) and its Clifford invariant lies in \(\operatorname{Br}(F)[2]\). Proving this class zero over \(F\) would give the entire remaining comparison in the range of \eqref{calc:45}. The descent just proved concerns the determinant of an isometry; the relative Hasse invariant still requires an argument.
\end{proof}

\begin{lemma}[The spectral norm expression for the Hasse sign]\label{calcs:D1.21}
The remaining Hasse sign is determined by the eigenvalue fields of the comparison endomorphism and the associated norm symbols. Its nilpotent part has no effect. The required comparison asks whether the product of these symbols is one.
\end{lemma}
\begin{proof}
Fix any allowed norm presentation in \eqref{calc:45}.

Write \(B_0=\operatorname{pol}H_0\), \(B=\operatorname{pol}H\), and define the \(B_0\)-self-adjoint \(X\) by \(B(v,w)=B_0((1+X)v,w)\). Its eigenvalues have positive valuation, or are zero, by the strict weighted estimate in \eqref{calc:46}. Let \(X_s\) be its semisimple part. For every distinct irreducible factor \(p\) of the minimal polynomial of \(X_s\), set
\begin{equation*}
\fitmath{.987\linewidth}{K_p=F[Y]/p,\quad \lambda_p=Y\bmod p,\quad u_p=1+\lambda_p,\quad
 r_p=N_{K_p/F}u_p,\quad n_p=[K_p:F].}
\end{equation*}
On \(W_p=\ker p(X_s)\) let \(m_p=\dim_{K_p}W_p\), \(k_p=(-1)^{n_p-1}m_p\). Define the regular symmetric \(K_p\)-bilinear form \(b_p\) uniquely by
\begin{equation*}
\fitmath{.987\linewidth}{B_0(v,w)=\ell_p\big(b_p(v,w)\big),\qquad
 \ell_p(y)=\Tr_{K_p/F}\big(y/p'(\lambda_p)\big).}
\end{equation*}
More explicitly \(b_p(v,w)\) represents \(a\mapsto B_0(av,w)\) under the perfect pairing \((a,y)\mapsto\ell_p(ay)\). Self-adjointness of the \(K_p\)-action gives bilinearity and symmetry. Its determinant is used only modulo squares.

The full ground sign is the following product of quadratic norm characters:
\begin{equation}\label{calc:48}
\fitmath{.86\linewidth}{\mathcal R_F=
 \prod_p (u_p,\det b_p)_{K_p}
 \prod_p (r_p,r_p)_F^{k_p(k_p-1)/2}
 \prod_{p<p'}(r_p,r_{p'})_F^{k_pk_{p'}} .}
\end{equation}
Any ordering of the factors can be used. This is also a criterion for signed agreement at a single tuple, since common scaling leaves the sign fixed.

Here is the proof. The commuting semisimple and nilpotent parts are polynomials in \(X\) over \(F\). This follows by lifting the simple residue root of each separable \(p\) in \(F[Y]/(p^a)\) through the nilpotent ideal and using the Chinese remainder theorem. The operator \(N=(1+X_s)^{-1}(X-X_s)\) is self-adjoint and nilpotent. The finite binomial sum for \((1+N)^{1/2}\) gives an exact \(F\)-isometry from the form with polar \(B\) to that with multiplier \(1+X_s\). The distinct summands \(W_p\) are mutually orthogonal, since their polynomial projectors are self-adjoint. Thus at \(p\) one is comparing the \(\ell_p\)-transfers of \(b_p/2\) and \(u_p b_p/2\), in quadratic polynomial notation.

For clarity, first use the one-dimensional \(K_p\)-form with polar coefficient one. The functional \(\ell_p\) extracts the coefficient of \(Y^{n_p-1}\). For \(n_p=2a\), the isometries in the proof of \eqref{calc:38} show that the ratio for coefficients \(u_p,1\) is \(W_F(r_p)^{-1}\). For \(n_p=2a+1\), the powers \(1,\ldots,\lambda_p^{a-1}\)
span a totally isotropic \(a\)-space for both transfers. Even
after multiplication by \(1+\lambda_p\) the products have degree
at most \(2a-1\), below the coefficient extracted by \(\ell_p\). The remaining line of the transfer at 1 has polar coefficient 1 modulo squares, by the anti-triangular determinant of the power basis. Multiplication by \(u_p\) scales the determinant by \(r_p\), so the other residual line has coefficient \(r_p\). The ratio is \(W_F(r_p)\); when \(a=0\) this is the ordinary one-dimensional formula. Diagonalizing \(b_p\) over \(K_p\) now gives the ratio
\((u_p,\det b_p)_{K_p}W_F(r_p)^{k_p}\), using the one-dimensional product law with character \(\psi_F\circ\ell_p\). Multiply over \(p\). Since \(\prod_p r_p^{m_p}=\det(1+X)\) is square by \eqref{calc:47}, \(\prod_p r_p^{k_p}\) is square as well. Applying the same product law over \(F\) to the remaining normalized indices yields \eqref{calc:48}, including the stated integer exponents for negative \(k_p\).

For example, a structural sufficient condition for ground isometry is that each \(u_p\) be a similarity factor of \(b_p\): isometries of its primary summands then transfer and sum over \(F\). For odd \(m_p\) this condition is just \(u_p\in K_p^{\times2}\). For even \(m_p\) it is the single norm condition
\((u_p,(-1)^{m_p/2}\det b_p)_{K_p}=1\), by comparing the Hasse invariants of \(b_p\) and \(u_pb_p\). If all \(m_p\) are even, the product of these last symbols is itself exactly \(\mathcal R_F\), by the norm projection formula in \eqref{calc:48}. No termwise norm condition is required by the original problem. What remains is to force the product in \eqref{calc:48} to be one from the incidence and norm identities defining \eqref{calc:45}.
\end{proof}

\subsection{Principal units and the pencil of norm forms}

\begin{lemma}[Generation of quartic principal units by five scalar endpoints]\label{calcs:D1.22}
Let \(D/F\) be totally ramified quartic with the same residue field, and let \(\beta\) have odd valuation. Every principal unit is a product of a ground principal unit and at most five normalized scalar endpoints or their inverses. Together with the quadratic factors, at most nine nonzero scalar probes suffice for the full comparison, uniformly in the conductor and characteristic.
\end{lemma}
\begin{proof}
Let \(D/F\) be any totally ramified quartic extension of complete discretely valued fields, with the same residue field, and let \(\beta\in D\) have odd valuation. This factorization is uniform in the characteristic, absolute ramification and valuation of \(\beta\). Choose \(w\in F^\times\beta^{\pm1}\) of \(D\)-valuation one and put \(w'=\varpi_F/w\) of \(D\)-valuation three. Then every element of \(U_D^1\) has the unique expression
\begin{equation}\label{calc:49}
\fitmath{.86\linewidth}{(1+\varpi_F h)(1+xw)
 \frac{(1+w)(1+z w)}{1+(1+z)w}(1+yw'),\qquad
                     h,x,z,y\in\OO_F .}
\end{equation}
Uniqueness concerns these four coordinates for the fixed \(w,\varpi_F\). In particular one ground unit and at most five normalized scalar endpoints or their inverses suffice, exactly and at every depth.

To see this, denote the fraction by \(J(z)\). Exact subtraction gives
\begin{equation*}
\fitmath{.987\linewidth}{\frac{J(z+\Delta)}{J(z)}
   =1+\frac{\Delta w^2}
       {(1+(1+z+\Delta)w)(1+z w)} .}
\end{equation*}
Changing \(x,z,y,h\) separately by \(\Delta\ne0\) therefore makes the leading increment a unit congruent to one times \(\Delta w,\Delta w^2,\Delta w',\varpi_F\Delta\), respectively. The four grades are \(4v_F(\Delta)+1,4v_F(\Delta)+2,4v_F(\Delta)+3,4v_F(\Delta)+4\). With concurrent changes the least grade is unique, since these are distinct residues modulo four; it cannot cancel. This proves injectivity. For existence, start at the zero coordinates and correct each successive grade of a desired principal unit using the parameter of its residue class. Its coordinate change has arbitrary leading residue, since the residue fields coincide. Each parameter converges in \(\OO_F\), and the exact product converges to the prescribed unit. The mixed factor \(J(z)\), with its leading increment in grade two, is what makes the construction work also in residue characteristic two.

Both \(w\) and \(w'\) are ground multiples of \(\beta\) or \(\beta^{-1}\). Each endpoint factor in \eqref{calc:49} is consequently \(1+t/\beta\) or \(1+\beta/t\), with the second expression used only for a nonzero factor parameter. Apply \eqref{calc:49} to \(x_D\) after removing its deepest term. This term is \(\beta^2\) when \(\beta\) is deepest, \(N_{H/F}c\) when \(c\) is deepest, and \(q^2\) when the scalar is deepest. The resulting unit is principal by the norm identity. Absorb the ground unit into \(g_D\). Restore the prescribed net lower multiplicity with the zero probe \(\beta+0\), which has no independent ground variable. Individual factors of grade \(>2v_D(2)\) can be absorbed into \(v_D'\); each remaining probe lies in the height window of \eqref{calc:33}. Together with the at-most-four lower factors on \(H\) in \eqref{calc:45}, this bounds the number of nonzero scalar probes in the full comparison by nine, independently of \(F\), the conductor and the chosen characters. This is an exact parametrization of the inputs used in the proof. The signs at its arbitrary parameters still have to be compared.
\end{proof}

\begin{lemma}[A bounded-dimensional ground-field Hasse comparison]\label{calcs:D1.23}
The remaining Hasse comparison can be expressed over the ground field using forms of dimension six for an odd test and seven for a dominating scalar translate. The bounds are independent of the conductor and ramification index. The assertion that the resulting Hasse expression is positive remains the absolute comparison.
\end{lemma}
\begin{proof}
We use the pairing \(P\) of \eqref{calc:41}. Split the space of independent input variables as
\begin{equation*}
\fitmath{.987\linewidth}{V_* =D\oplus H\oplus F^{\,I},\qquad V=V_*\oplus\bigoplus_t F e_t ,}
\end{equation*}
where \(t\) runs over the nonzero auxiliary probes, kept distinct by occurrence when necessary. The optional coordinate in \(V_*\) is the dominating \(q\). There are at most nine further coordinates by \eqref{calc:49}. Write \(M_a\) for multiplication by the input coefficients and \(A_{0,*}(x)=\langle M_a x,x\rangle/2\) on \(V_*\). For each probe put
\(p_t=t-t^2P(e_t,e_t)=t(1-T_t),\qquad L_t(x)=P(M_a x,t e_t).\)
In particular \(p_t\ne0\), since \(T_t\) has positive valuation or is zero by \eqref{calc:41}. On \(V_*\) form the regular quadratic polynomial
\begin{equation*}
\fitmath{.987\linewidth}{B_*(x)=A_{0,*}(x)-\tfrac12P(M_a x,M_a x)-\sum_t\frac{L_t(x)^2}{2p_t}.}
\end{equation*}
Then the exact discrepancy is
\begin{equation}\label{calc:50}
\fitmath{.86\linewidth}{\mathcal R_F=\gamma_F(\mathcal B)\,
       \frac{\gamma_F(B_*)}{\gamma_F(A_{0,*})}
       \prod_t\frac{W_F(p_t)}{W_F(t)}.}
\end{equation}
The first factor is explicitly \eqref{calc:40}, which uses only ground-field quantities.

Indeed put \(A_0(v)=\langle M_a v,v\rangle/2\) and \(A_1(v)=A_0(v)-P(M_a v,M_a v)/2\) as in \eqref{calc:45}. No row of \eqref{calc:33} contains two auxiliary probes, so \(P(e_t,e_{t'})=0\) for distinct probes. In the variables \(x+\sum_t y_t e_t\), all mixed terms between \(x\) and the probes are \(-\sum_t y_tL_t(x)\). Completing the independent squares decomposes \(A_1\) into \(B_*\) and the lines \(p_t y_t^2/2\), while \(A_0\) decomposes into \(A_{0,*}\) and the lines \(t y_t^2/2\). Regularity follows from \eqref{calc:42}. The isometry \(C\simeq A_0\perp(-A_1)\) from \eqref{calc:45} and the index identity in \eqref{calc:42} give \eqref{calc:50}.

Formula \eqref{calc:50} can use Hilbert symbols over \(F\) alone, without eigenvalue extensions. For \(J=A_{0,*},B_*\) write \(d_J=\det\operatorname{pol}J\) and \(h_J\) for its Hasse sign in polar coefficients. The middle ratio in \eqref{calc:50} is \(h_{B_*}h_{A_{0,*}}W_F(d_{B_*})/W_F(d_{A_{0,*}})\). Across \eqref{calc:40} and \eqref{calc:50} the product of the arguments of all \(W_F\), with their signed multiplicities, is square. Indeed the two factorizations of \eqref{calc:33} show that \(\prod_{K,i}r_{Ki}^{m_{Ki}}\) is square: its numerator before removal of square factors is \(r^2/(N_{H/F}z_T)^{4I}\), and the ground factors have even field degrees. Thus the full product of arguments is congruent to \(r\,\det(\operatorname{pol}A_1)/\det(\operatorname{pol}A_0)=r\,\det_F(1-SM_a)\), which is square by \eqref{calc:47}. For ground arguments \(v_l\) of multiplicities \(k_l\) with square product, the normalized-index product is \(\prod_l(v_l,v_l)_F^{k_l(k_l-1)/2}\prod_{l<l'}(v_l,v_{l'})_F^{k_lk_{l'}}\) by the product law, as in \eqref{calc:48}. This removes every normalized index in \eqref{calc:50}. The outstanding assertion is that this ground-field Hasse expression is \(+1\) for the norm data of \eqref{calc:45}.
\end{proof}

\begin{lemma}[The norm pencil and its critical polynomial]\label{calcs:D1.28}
Let $T$ be dyadic, $D/T$ a separable quartic field and $H/T$
quadratic \'etale. Take $\beta\in D^\times$ and a generator
$c\in H^\times$, and put $P(Z)=N_{D/T}(Z-\beta)$.
The joint norm form is a quadratic transfer of its rank-one perturbation pencil, whose polar determinant is
\[
 d_D\bigl(P(Z)-ZP'(Z)\bigr),
\]
where \(d_D\) is the determinant of the trace pairing. If $D/T$ is totally ramified and $v_D\beta$ is odd, then
$-(P-ZP')/3$ defines a quartic field, and \eqref{calc:78b}
gives the simultaneous diagonalization and its inverse.
\end{lemma}
\begin{proof}
We compute the sign in \eqref{calc:50} by choosing
the scalar presentation at the defining and critical elements
simultaneously. We first give the linear algebra and the local
estimates needed for this choice.

Let $T$ be dyadic, $D/T$ a separable quartic field,
$H/T$ quadratic \'etale, $E=D\otimes_T H$, and $\tau$ the
involution over $D$. Take $\beta\in D^\times$ and a generator
$c\in H^\times$ with trace $p_c$ and norm $v$.
Put $J=T[\eta]/(\eta^2-v)$,
$\mu=(p_c+2\eta)/(2\eta)$,
$P(Z)=N_{D/T}(Z-\beta)$, and $R=P-ZP'$.
The joint form and its pencil are
\[
 \begin{aligned}
 q_M(x)&=\Tr_{D/T}(\beta N_{E/D}x)+\Tr_{H/T}(c e_{2,E/H}(x)),\\
 \mathfrak b_Z(X)&=\tfrac12\{\Tr_{D/T}((\beta-Z)X^2)
                              + Z(\Tr_{D/T}X)^2\}.
 \end{aligned}
\]
Writing $d_D$ for the determinant of the trace pairing, we have
\begin{equation}\label{calc:78a}
\fitmath{.987\linewidth}{q_M\simeq\Tr_{J/T}(\mu\mathfrak b_\eta),
 \qquad \det(\mathfrak b_Z^{\rm pol})=d_D R(Z).}
\end{equation}
Indeed $x+y\eta\mapsto x+y\bar c$ intertwines $\eta$ with
$\bar c\tau$. For the pairing $\Tr_{E/T}(x\tau y)$ the
quadratic-coordinate matrix is
$\left(\begin{smallmatrix}2&p_c\\p_c&2v\end{smallmatrix}\right)$,
just as for $\Tr_{J/T}(\mu XY)$. Relative to this pairing the polar
operator is $\beta+\bar c\tau(e\Tr_{E/H}-1)$, where $e=1\in D$,
by $2e_2(x)=(\Tr x)^2-\Tr(x^2)$. This gives the transfer.
The rank-one determinant formula gives the second assertion
since $\Tr_{D/T}((\beta-Z)^{-1})=-P'(Z)/P(Z)$.

The scalar \(\mu\) is a unit of the algebra \(J\) since
\(p_c^2-4v\ne0\). The determinant calculation is a polynomial
identity, so it includes the values where the diagonal part
of the pencil is singular.

For the critical field assume now that $D/T$ is totally ramified
and $v_D\beta$ odd. The coefficients of $R$ are those of $P$
multiplied in degree $i$ by $1-i$. The constant and leading
multipliers are units. Thus $-R/3$ has the same single Newton
slope of denominator four, hence is irreducible and separable.
Also $P,R$ are coprime since $P$ is separable and $P(0)\ne0$.

There is also a simultaneous diagonalization with its actual transfer weight. Set
\begin{equation*}
\fitmath{.987\linewidth}{B_1=e\Tr_{D/T}-1,\qquad
 A=m_\beta-\frac13e\Tr_{D/T}(\beta\,\cdot),
 \qquad K=T[\rho]=T[Z]/(-R(Z)/3).}
\end{equation*}
Then \(B_1(Z-A)=m_\beta+ZB_1\) and the characteristic polynomial of \(A\) is \(-R/3\). The vector \(e\) is cyclic: its successive images under \(A\) have leading terms \(1,\beta,\beta^2,\beta^3\). Thus
\(I:K\longrightarrow D\), \(f(\rho)\mapsto f(A)e\), is an isomorphism. With
\begin{equation*}
\fitmath{.987\linewidth}{\gamma=-\frac{9P'(\rho)}{R'(\rho)},}
\end{equation*}
one has, for every \(Z\),
\begin{equation}\label{calc:78b}
\fitmath{.86\linewidth}{{\mathfrak b_Z(IY)=\frac12\Tr_{K/T}
                  (\gamma(Z-\rho)Y^2),\qquad
 I^{-1}(y)=\frac13\Tr_{D/T}
                          \frac{\beta y}{\beta-\rho}.
 }}
\end{equation}
The trace in the inverse formula is extended $K$-linearly to
$D\otimes_T K$, where $\beta-\rho$ is invertible by coprimality.
Indeed $(Z-A)^{-1}e=-3P(Z)/(R(Z)(Z-\beta))$ by substitution.
Pairing with $B_1e=3e$ gives $-9P'(Z)/R(Z)$.
As $A$ is self-adjoint for $\Tr_{D/T}(xB_1 y)$, the residues
give its diagonal weights on the cyclic basis. The proposed
inverse sends $e$ to one since
$\Tr_{D/T}(\beta/(\beta-\rho))=4-\rho P'(\rho)/P(\rho)=3$,
and sends $Ay$ to $\rho I^{-1}(y)$ by the same equality.
In particular pairing with $e$ gives

\begin{equation*}
\fitmath{.86\linewidth}{\Tr_{D/T}(y)
          =\frac13\Tr_{K/T}(\gamma I^{-1}(y)).}
\end{equation*}
\end{proof}

\begin{lemma}[Independence of the finite scalar presentation]\label{calcs:D1.31}
In the Witt comparison one may use any finite factorizations
of $x_D,x_H$ with the valuation factors and net lower
multiplicities of \eqref{calc:33}, even if some scalar endpoints
lie outside the initial stationary window. A sufficiently high
common scaling permits a window containing the whole list.
The normalized Witt class is independent of the factorizations
over the original field. This assertion concerns \(U=\mathcal B-C+C_0\).
To use \([H]-[H_0]\) in its place as in \eqref{calc:45}, one
retains the quadratic-field normalization, or equivalently checks
that the residual sign \(\kappa_H(\ell_H/r_H^0)\) is one.
\end{lemma}
\begin{proof}
\proofstep{1}{Exact paired presentations in the Witt comparison}\hypertarget{proofstep:3426310}{}  The finite list of probes may contain endpoints outside the window initially used in \eqref{calc:26}. This can be handled on the original scalar orbit. Fix the list and all fields. After a common scaling of height \(H\), all row and input depths are \(H+d_j\) with fixed offsets \(d_j\). Choose a fixed \(B\) larger than every such offset in absolute value, every raw additive conductor, all different and logarithm thresholds, and rounding margins. We use the normalized upper and lower window bounds
\(R=H/2+4B\) and \(L=H/2-6B\), rounded appropriately in each field. The products and norm pullbacks are ordinary on the upper bound.
In fact \(2R-e>H+\max d_j\) even after rounding, so the
quadratic term of the exponential is invisible there as well.
For logarithmic degree \(n\ge4\) we have
\(v_F(n)\le(n-2)e\). Thus \(L-1>2e\) makes
\(n(L-1)-v_F(n)\ge3(L-1)\), also valid in degree three
since \(3\) is a unit. Their Tate stationary support has lower bound \(H+d_j+\nu_M-R\), lying between \(L\) and \(R\), where \(\nu_M\) is the normalized raw additive conductor. For sufficiently large \(H\), the estimates
\begin{equation*}
\fitmath{.987\linewidth}{L>2e,\qquad
 -H-d_j+3(L-1)>\nu_M,\qquad
 (\nu_M-R)+2(L-1)-e>\nu_M}
\end{equation*}
make the cubic logarithm error and the offset-quadratic error
invisible, uniformly for all allowed midpoint offsets. Thus
\eqref{calc:26} and \eqref{calc:34} hold for
the entire list at sufficiently high common scalings. The
ground and remainder factors are as in \eqref{calc:33}, so the
actual scalar comparisons give a phase independent of the offsets
for this list. The diagonal bounds for \(D,H\) use the same
congruence of the norm factorizations and the integral Taylor
expansions from \eqref{calc:29}. Distinct depths suffice for those
expansions. The ground diagonal and mixed gains also use only
the strict depth orders. Hence the
\hyperlink{self-dual-absorption}{lattice calculation}
gives the index of \(U\) for the enlarged window.

To compare two presentations take their union for the choice of
the window. Their actual discrepancies agree at all sufficiently
deep common scalings, which include representatives of every square
class. The \hyperlink{witt-common-scale}{scaling calculation}
is algebraic and applies to both original virtual forms. Thus
their difference has index one after every scaling. Both have
dimension zero by the prescribed lower counts. The product rule
and nondegeneracy of the Hilbert pairing give equal determinant
ratios, and local classification gives equality in the Witt group.
This proves independence without applying the logarithmic expansion
at the original heights. The additional sign for the norm forms
was computed at the end of Lemma~\ref{calcs:D1.18}.
\end{proof}

\subsection{Trace-one lifts and perturbations}

\begin{lemma}[Trace-one lifts for the norm transfers]\label{calcs:D1.34}
Let \(D/F\) be a primitive totally ramified quartic, \(H/F\) a
ramified quadratic extension, and \(E=DH\). Let \(j_D\) be the
break of \(E/D\) and \(w_H=\delta_{E/H}-3\). The forms
\(\Tr_{H/F}(c e_{2,E/H})\) and \(\Tr_{D/F}(\beta N_{E/D})\)
admit bilinear lifts whose operators and raw trace adjoints have
orders at least \(v_F(c)-w_H/24\) and \(v_F(\beta)-j_D/8\),
respectively. For \(e_{2,D/F}\) the loss is \(w/12\).
\end{lemma}
\begin{proof}
Let $D/F$ be a primitive totally ramified quartic,
$w=\delta_{D/F}-3$, $H/F$ a ramified quadratic of break $j$,
and $E=DH$. We use the extended ground valuation.

\proofstep{1}{Trace-one losses from the ramification filtration}\hypertarget{proofstep:3428628}{}  Let \(L\) be the normal closure of \(D/F\), put \(M=LH\), and set
\(u=w/3,\qquad m=e(L/D)\in\{1,3\}.\)
The group of \(L/F\) is \(A_4\) or \(S_4\), its wild group is \(V_4\), and its inertia is contained in \(A_4\). The field \(H\) is disjoint from \(L\): the only possible quadratic subfield of \(L/F\) is its unramified sign field. Hence \(\Gal(M/F)=\Gal(L/F)\times C_2\).

For every positive upper index up to \(\min(u,j)\), the ramification subgroup projects onto both \(V_4\) and \(C_2\). A proper subdirect subgroup would be the graph of a nonzero homomorphism \(V_4\to C_2\), stable under the order-three action. No such homomorphism exists. The positive filtration is therefore \(C_2^3\) until the first break, and then consists of the deeper factor alone. This also proves the assertion at \(j=u\), without an extra cancellation case. Inertia has order \(8m\), and the lower breaks of a source involution and the test involution are respectively
\begin{equation*}
\fitmath{.86\linewidth}{(b_D,b_H)=
 \begin{cases}
   (m(2u-j),mj),&j\le u,\\
   (mu,m(4j-3u)),&j\ge u.
 \end{cases}}
\end{equation*}
These are obtained by integrating the indices of the displayed upper groups. Let \(j_D\) be the break of \(E/D\), and \(w_H=\delta_{E/H}-3\). The same formulas give
\begin{equation}\label{calc:84c}
\fitmath{.86\linewidth}{j_D=b_H/m,\qquad w_H=3b_D/m,
 \qquad
 \ell_H=\frac{j_D}{8},\qquad \ell_D=\frac{w_H}{24},\qquad
 \ell_H+\ell_D=\frac14\max(u,2j-u).}
\end{equation}
The meaning of the last two numbers is an actual bound for bilinear lifts, not just a break comparison.

\proofstep{2}{Quartic lift from the unordered-pair norm}\hypertarget{proofstep:3430367}{}  Label the four embeddings of \(D\) by \(1,2,3,4\). Let \(J\) be the pointwise stabilizer of \((1,2)\), and \(U\) the setwise stabilizer of \(\{1,2\}\), in \(\Gal(L/F)\). Define
\(K=L^JH,\qquad A=L^UH.\)
Here \(E\subset K\), \([K:E]=3\), \([A:H]=6\), and \(K/A\) is quadratic. If \(\sigma\) is its nontrivial automorphism, then
\begin{equation*}
\fitmath{.86\linewidth}{e_{2,E/H}(x)=\Tr_{A/H}(x\sigma x).}
\end{equation*}
Each unordered pair occurs exactly once in this trace. If the quartic group is \(A_4\), then \(K=M\). If it is \(S_4\), then \(J=\langle(34)\rangle\), and \(M/K\) is unramified quadratic because this transposition lies outside inertia. In either case \(e(K/F)=8m\), and the different exponent of \(K/A\) is \(b_D+1\). In the \(S_4\) case the inertia in \(M/A\) is generated by \((12)(34)\); different transitivity through the unramified \(M/K\) gives the same exponent.

The trace ideal of \(\pp_K^{-b_D}\) is \(\OO_A\), whereas
that of \(\pp_K^{1-b_D}\) is \(\pp_A\). Hence there exists
\(b\in K\) with
\begin{equation*}
\fitmath{.987\linewidth}{\Tr_{K/A}b=1,\qquad v_K(b)=-b_D,
             \qquad v_F(b)=-\ell_D.}
\end{equation*}
For \(c\in H\), the form \(\Tr_{H/F}(c e_{2,E/H}(x))\) has the exact nonsymmetric bilinear lift
\((x,y)\longmapsto\Tr_{K/F}(c b x\sigma y).\)
Its raw-trace operator on \(E\) and its adjoint are
\begin{equation*}
\fitmath{.987\linewidth}{T(y)=\Tr_{K/E}(c b\sigma y),\qquad
 T^*(x)=\Tr_{K/E}(c\sigma(b)\sigma x).}
\end{equation*}
Thus both have order at least \(v_F(c)-\ell_D\). The trace to \(E\) loses no valuation and introduces no factor of two or three. All these maps are defined over \(F\).

For the test norm \(\Tr_{D/F}(\beta N_{E/D}(x))\), the quadratic extension \(E/D\) has different exponent \(j_D+1\). A trace-one element of \(E/D\) can have \(E\)-valuation \(-j_D\), giving the two-sided loss \(\ell_H=j_D/8\). This proves both lift bounds in \eqref{calc:84c}. The ramification and trace-ideal inputs are the standard local ones, as in \cite[Chapter~III, \S3, and Chapter~IV, \S\S1--3]{SerreLF}.
The same construction without $H$ gives the lift on $D/F$
itself. With $K_0=L^J$, $A_0=L^U$, the inertia index of $K_0/F$
is $4m$, and the nontrivial inertia element over $A_0$ has lower
break $mu$ by the single upper break $u$. Thus a trace-one
element for $K_0/A_0$ has ground valuation $-mu/(4m)=-w/12$.
The two adjoint bounds above hold with loss $w/12$.
\end{proof}

\begin{lemma}[A weighted perturbation criterion for isometry]\label{calcs:D1.35}
Let a block-diagonal dominant polar form have valuation-preserving normalized blocks and diagonal bilinear lifts of losses \(\ell_i\ge0\). If the normalized error lift and its adjoint satisfy
\begin{equation}\label{calc:85i}
\fitmath{.86\linewidth}{\ord(E_{ij})
                  \ge(\ell_i+\ell_j)/2+\rho,\qquad \rho>0}
\end{equation}
in the depth-weighted filtration, then the perturbed and dominant forms are isometric over the ground field.
\end{lemma}
\begin{proof}
Let the dominant polar operator $B_0$ be block diagonal on a
finite direct sum. In block $i$ of coefficient depth $d_i$,
suppose the normalized polar and its inverse preserve valuation
and a diagonal bilinear lift $L_0$ has loss $\ell_i\ge0$.
We use the filtration $v(x_i)-d_i/2$ and adjoint
$T^\dagger=B_0^{-1}T^*B_0$. The estimate \eqref{calc:85i} applies
to both $B_0^{-1}L_{\rm error}$ and its $\dagger$-adjoint.
Put $b_i=\ell_i/2$ and $Q_0=B_0^{-1}L_0$. Its diagonal
orders are at least $-2b_i$. The same holds for its adjoint
since \(Q_0^\dagger=1-Q_0\). We keep a lift \(E_n\) of the
current residual on the diagonal, measured using \(B_0\).
Equality on the diagonal suffices throughout. Start with $A_0=1$ and let $E_0$
be the negative normalized perturbation lift. For
$Q_n=A_n^\dagger Q_0 A_n$ take
\[
 T_n=-(A_n^\dagger A_n)^{-1}E_n,\qquad
 A_{n+1}=A_n(1+T_n),\qquad E_{n+1}=T_n^\dagger Q_nT_n .
\]
Indeed \(Q_n+Q_n^\dagger=A_n^\dagger A_n\).
At a vector \(x\) the cross term is
\(B_0(x,A_n^\dagger A_n T_n x)=-B_0(x,E_nx)\).
It cancels the residual, leaving \(B_0(x,E_{n+1}x)\).
This argument needs no symmetric lift of the error. Products and geometric inverses
of identity plus errors of orders $b_i+b_j+\rho$ retain those
bounds, also for the adjoints. Hence $(Q_n)_{ij}$ has order
at least $-b_i-b_j$. If the surplus of $E_n$ is $\rho_n$, that
of $T_n$ is at least $\rho_n$, and every term in the last
product has order at least
\[
 (b_i+b_k+\rho_n)-(b_k+b_l)+(b_l+b_j+\rho_n)
       = b_i+b_j+2\rho_n .
\]
The surplus doubles, so both the changes of basis and their
inverses converge, giving the isometry.
\end{proof}

\begin{lemma}[Affine offsets in scalar Gaussian factors]\label{calcs:D1.36}
In the high-conductor scalar-leading range, the permitted affine offsets preserve the required powers of the scalar Gaussian factors. These identities remove those Gaussian factors with their signs; they do not remove independent row contrasts from the joint quadratic form.
\end{lemma}
\begin{proof}
Keep the high-conductor hypotheses of \eqref{calc:31}, with a dominating scalar coefficient \(q\in F^\times\). Write
\begin{equation*}
\fitmath{.987\linewidth}{e=v_F(2),\quad h=-v_F(q),\quad
 \alpha=h-s/4>0,\quad \eta=h-B_0/2>0,\quad
 \Delta=\alpha+\eta .}
\end{equation*}
Here $\eta$ is a positive odd half-integer and $j$ is the
break of the quadratic field $H/F$.

\proofstep{1}{Affine offsets cancel fourth and eighth powers}\hypertarget{proofstep:3435728}{}  We first record the offset argument, since replacing an affine characteristic coset by its annihilator lattice would give an invalid shortcut here. Suppose \(\psi_M\) has conductor ideal \(\pp_M^\nu\), \(v_M(a)=-n\), and \(e_M=v_M(2)\). On the ordinary midpoint ideal \(J=\pp_M^m\), equation \eqref{calc:32} prescribes the additive character
\(x\longmapsto\psi_M(a x^2/2).\)
It is trivial on \(\pp_M^R\), where
\begin{equation*}
\fitmath{.987\linewidth}{R=\left\lceil\frac{n+e_M+\nu}{2}\right\rceil.}
\end{equation*}
In the two applications below, \(R\ge m\). Additive duality on \(J/\pp_M^R\) supplies a representative \(u\in\pp_M^{\nu-R}\). Every other permitted representative differs by \(J^\perp=\pp_M^{\nu-m}\), which is contained in that same ideal. Consequently every allowed offset satisfies
\begin{equation*}
\fitmath{.987\linewidth}{v_M(u)\ge\nu-R
                 =\left\lfloor\frac{\nu-n-e_M}{2}\right\rfloor .}
\end{equation*}
For \(H\), take \(\nu=1-j,\ n=B_0,\ e_M=2e\); its ordinary midpoint is \(m=(B_0+1)/2\), and \(R-m=e-\lfloor j/2\rfloor\ge0\). For the ground scalar, take \(\nu=1,\ n=h,\ e_M=e,\ m=\lfloor h/2\rfloor+1\). These give
\begin{equation*}
\fitmath{.987\linewidth}{\begin{gathered}
 v_H(u_H)\ge-h-e+\eta+\tfrac12-\lceil j/2\rceil,\qquad
 v_H(u_q)\ge-h-e,\\
 v_H\!\left(\frac{2(u_H+u_q)^2}{q+c}\right)
 \ge 2\min\!\left(0,\eta+\tfrac12-\lceil j/2\rceil\right)
 \ge1-j,\\
 v_F(4u_q^2/q)\ge e\ge1.
 \end{gathered}}
\end{equation*}
The middle inequality uses \(\eta\ge1/2\). For odd \(j\) its worst value is exactly \(1-j\); for even \(j\) it is stronger. The bound on the last valuation is \(e\) or \(e+1\), depending on parity.
Equality need not hold. For instance if \(e=1\) and \(h\) is even,
\(u_q=0\) satisfies \eqref{calc:32} since \(v_F(qx^2/2)\ge1\)
on the scalar midpoint.

With \(G_M\) as in \eqref{calc:33}--\eqref{calc:34}, the one-dimensional Weil-index identities now give
\begin{equation}\label{calc:86b}
\fitmath{.86\linewidth}{{G_H(q+c,u_H+u_q)^4=1,\qquad
 G_F(q,u_q)^8=1,\qquad
 \lambda_{H/F}^4=1,\qquad
 \mu_H(q+c)^4=1 .
 }}
\end{equation}
Indeed \(\gamma_H(a)^4=(-1,-1)_H=1\), by \((-1,-1)_H=(-1,N_{H/F}(-1))_F=1\). Also the completed-square phase is annihilated by the displayed \(H\)-valuation. The ground eighth power follows from its displayed valuation and \(\gamma_F(a)^8=1\). Also \(\lambda_{H/F}^2=\kappa_{H/F}(-1)\), so its fourth power is one. Finally apply the upper scalar identity \eqref{calc:34} on \(H\) at \(q\) and raise it to the fourth power. This proves the last identity, with the same allowed offsets. These identities remove actual Gaussian factors; they do not delete independent row contrasts from an existing quadratic form.
\end{proof}

\subsection{Trace estimates and quadratic transfer}

\begin{lemma}[Trace bounds for quartic norm coefficients]\label{calcs:D1.40}
Let \(D/F\) be primitive totally ramified quartic, put \(u=w_D/3\), and use the extended ground valuation. For \(a\in D^\times\), with \(t=v_F(a)\),
\begin{equation}\label{calc:91b}
\fitmath{.86\linewidth}{{\begin{gathered}
 v_F(e_{1,D/F}(a))\ge t+3u/4,\qquad
 v_F(e_{2,D/F}(a))\ge2t+u/2,\\
 v_F(e_{3,D/F}(a))\ge3t+3u/4,\qquad
 v_F(e_{4,D/F}(a))=4t.
 \end{gathered}}}
\end{equation}
The second bound follows from the unordered-pair norm identity without division by two.
\end{lemma}
\begin{proof}
For the primitive totally ramified quartic $D/F$ put
$u=w_D/3$, where $w_D=\delta_{D/F}-3$. We shall use the following
bound for both orders of the depths in \eqref{calc:100a}.

\proofstep{1}{Trace bound for the second coefficient}\hypertarget{proofstep:3439090}{}  Set \(v_F(0)=+\infty\). The first inequality is the trace ideal of \(D/F\), whose different exponent is \(3+w\). The third follows from
\(e_{3,D/F}(a)=N_{D/F}(a)\Tr_{D/F}(a^{-1}),\)
and the fourth is the norm valuation.

For the second inequality, use the ordered-pair and unordered-pair fields \(K_0/A_0\) of the four source embeddings, as in Lemma~\ref{calcs:D1.34}. They have degrees twelve and six over \(F\), with \(K_0/A_0\) quadratic. If \(m\in\{1,3\}\) is the tame inertia index of the source normal closure, then
\begin{equation*}
\fitmath{.987\linewidth}{e(K_0/F)=4m,\qquad e(A_0/F)=2m,\qquad
 \delta_{K_0/A_0}=mu+1.}
\end{equation*}
In the \(S_4\) case the normal cover of \(K_0\) is unramified, so the same different calculation applies. The source single-break filtration and different transitivity give
\begin{equation*}
\fitmath{.987\linewidth}{\delta_{K_0/F}=4m-1+3mu,\qquad
 \delta_{A_0/F}=2m-1+mu.}
\end{equation*}
For an integral valuation index \(k\), the trace ideal of \(A_0/F\) therefore has exponent
\begin{equation*}
\fitmath{.987\linewidth}{\left\lfloor\frac{k+2m-1+mu}{2m}\right\rfloor
       =\left\lceil\frac{k+mu}{2m}\right\rceil
       \ge\frac{k}{2m}+\frac u2.}
\end{equation*}
Thus this trace increases normalized valuation by at least \(u/2\). The exact unordered-pair identity
\(e_{2,D/F}(a)=\Tr_{A_0/F}N_{K_0/A_0}(a)\)
has norm input of normalized valuation \(2t\), proving \eqref{calc:91b}. Each unordered pair occurs once; there is no division by two. The argument works over \(F\) and does not assume that the primitive quartic is Galois.
\end{proof}

\begin{lemma}[Quadratic transfer and elimination of the test block]\label{calcs:D1.47}
Let \(D/F\) be a totally ramified primitive quartic and
\(H/F\) ramified quadratic of break \(j\). Let \(\beta,c\)
have odd valuations in \(D,H\), respectively. Write
\(N_{D/F}(X-\beta)=P(X)\), \(P(-c)=h_0+h_1c\).
At fixed \(N_H c\), the sign of the joint form relative to a
split pair is given by \eqref{calc:99h}. If \(h_1\ne0\), put
\(A=h_0/h_1\). Then \(v_F(A)<v_F(c)\). After elimination of the
joint block, the binary in the test coordinate is isometric to
\(A N_H\). Its inverse polar has order at least \(-v_F(A)\),
and a bilinear lift in the original coordinates has loss at most
\(j/2\) relative to \(v_F(A)\).
\end{lemma}
\begin{proof}
The full comparison \eqref{calc:100a} will use just two
facts about the joint form. The first compares it with a split
form at fixed norm. The second eliminates the test block while
retaining the terms coupling it to the source. Neither requires a
lower bound on the positive depth gap.

\proofstep{1}{Variation at fixed norm}\hypertarget{proofstep:3441824}{} 

Let $D/F$ be a separable quartic field over a dyadic field, with
discriminant class $d_D$, and let $H/F$ be quadratic \'etale.
Write $E=D\otimes_F H$, $c\in H^\times$ a generator,
$p=\Tr_H c$, $v=N_Hc$, $D_p=p^2-4v$ and
$\kappa_H=(D_p,\cdot)_F$. For $\beta\in D^\times$ put
\[
 P(X)=N_D(X-\beta)=X^4-E_1X^3+E_2X^2-E_3X+n,\qquad
 R=P-XP'.
\]
Assume $B=v_F\beta\ne C=v_F(v)/2$ and $v_Fp\ge C$.
Apply \eqref{calc:78a} with $T=F$ and $\eta=\xi$.
In $J=F[\xi]/(\xi^2-v)$ write $\mu_p=(p+2\xi)/(2\xi)$.
For clarity we display the dependence of the joint form on the
trace at this fixed norm:
\begin{equation}\label{calc:99c}
\fitmath{.987\linewidth}{q_M(p)\simeq\Tr_{J/F}(\mu_p\mathfrak b_\xi),
 \qquad \det(\operatorname{pol}\mathfrak b_\xi)=d_D R(\xi).}
\end{equation}
The same formula holds for any distinct split pair of product
$v$, with no restriction on its trace.

For two such traces $p,p'$ the difference of the forms transfers
$(\langle\mu_p\rangle-\langle\mu_{p'}\rangle)[\mathfrak b_\xi]$
in $I^2(J)$. Trace transfer preserves the Clifford sign there,
with signs multiplied for split $J$. Indeed for a quadratic field
the transfer determinant in rank $r$ is $d_J^rN_{J/F}(\det)$,
so $I^2$ maps into $I^2$. Both groups have order two by local
quadratic-form classification. To detect the nonzero element write
$\lambda(a)=\langle a\rangle-\langle1\rangle$.
The transfer of $\operatorname{res}\lambda(a)\lambda(z)$ has
sign $(a,N_{J/F}z)_F$ by projection and the determinant formula.
In the ramified case take $a$ unramified nonsquare and $z$ a
uniformizer. In the unramified case take $a$ a ground uniformizer
and $N z$ an unramified nonsquare unit, possible by residue norm
surjectivity and successive residue traces. Both signs are $-1$.
For the product algebra transfer is addition. Consequently
\begin{equation}\label{calc:99d}
\fitmath{.86\linewidth}{\frac{\gamma_F(q_M(p))}{\gamma_F(q_M(p'))}
       =(\mu_p/\mu_{p'},d_D R(\xi))_J .}
\end{equation}

\proofstep{2}{A ground square class}\hypertarget{proofstep:3443823}{} 

Write $D_0=n-E_2v-3v^2$, $L=E_1v$, $S_p=D_0-Lp$ and
$P(-c)=h_0+h_1c$. Expansion using $c^2=pc-v$ gives
\begin{equation}\label{calc:99e}
\fitmath{.987\linewidth}{R(\xi)=D_0+2L\xi,\qquad
 h_0=S_p-vD_p .}
\end{equation}
Since $v_F E_i\ge iB$, the unique leading term of $D_0$ is $n$
if $B<C$ and $-3v^2$ otherwise. Thus $v_F D_0=4\min(B,C)$ and
$v_F(L\xi/D_0)\ge B+3C-4\min(B,C)>0$ in each component.
In particular $S_p/D_0$ is principal. Hensel's lemma gives
a unique $U\equiv1\bmod\pp_F$ with
$U^2-U+vL^2/D_0^2=0$. Putting $A=D_0 U$ gives
\[
 R(\xi)=A(1+L\xi/A)^2,\qquad
 S_p=A\,N_{H/F}(1-Lc/A),
\]
both by $A+vL^2/A=D_0$. Thus $N_{J/F}R(\xi)$ is square.
The transfer determinant in \eqref{calc:99c} is
therefore square, so each transferred form has class in $I^2(F)$.

Take $p'=c_1+c_2$ with $c_1c_2=v$, $c_1\ne c_2$ in $F^\times$.
In \eqref{calc:99d} the denominators $2\xi$ cancel.
Norm projection and $p'^2-4v=(c_1-c_2)^2$ give
\[
 (\mu_p/\mu_{p'},d_DR(\xi))_J=(D_p,d_D A)_F=\kappa_H(d_DS_p).
\]
This uses no specialization at $S_{p'}$. The split reference is
\begin{equation}\label{calc:99g}
\fitmath{.987\linewidth}{q_{\rm sp}(x_1,x_2)=
 \Tr_D(\beta x_1x_2)+c_1 e_{2,D/F}(x_1)+c_2 e_{2,D/F}(x_2).}
\end{equation}
Its class depends only on $v$. Indeed the change
$(c_1,c_2)\mapsto(tc_1,c_2/t)$ amounts to scaling by $t$
and substituting $x_2/t$ for $x_2$, and $I^3(F)=0$.
This also permits equal split entries after the comparison.

\proofstep{3}{The last norm grade}\hypertarget{proofstep:3445303}{} 

Now suppose $H$ is ramified of break $j$ and $v_H(c)$ is odd.
Then $v_F(D_p/v)=j$, since $c$ is a ground multiple of a
uniformizer and the different exponent is $j+1$. With
$r=c/\bar c$ the identity
\[
 N_H(1+t(1-r))=1-(t+t^2)D_p/v
\]
exhibits the trace-zero hyperplane of the last grade as norms.
The norm character is nontrivial on $U_F^j/U_F^{j+1}$ by
the break, and is therefore the unique nontrivial character of
this quotient killing that hyperplane. Hence
$\kappa_H(1+xD_p/v)=
(-1)^{\Tr_{k_F/\mathbf F_2}\bar x}$ for $x\in\OO_F$.
In $h_0/S_p=1-(v^2/S_p)D_p/v$ the multiplier has residue zero
for $B<C$ and one for $B>C$. This includes $j=2e$.
Writing $f=[k_F:\mathbf F_2]$, we have proved
\begin{equation}\label{calc:99h}
\fitmath{.987\linewidth}{\gamma_F(q_M(p))=\gamma_F(q_{\rm sp})\kappa_H(d_Dh_0)
 \begin{cases}1,& B<C,\\(-1)^f,&B>C .\end{cases}}
\end{equation}
In particular this comparison permits a change of quadratic
field. For ramified \(H_i/F\) and odd \(v_{H_i}c_i\) with the
same norm \(v\), write \(p_i=\Tr_{H_i/F}c_i\) and
\(P(-c_i)=h_{0,i}+h_{1,i}c_i\). Then
\[
 \frac{\gamma_F(q_M(p_1))}{\gamma_F(q_M(p_2))}
 =\frac{\kappa_{H_1}(d_Dh_{0,1})}{\kappa_{H_2}(d_Dh_{0,2})}.
\]
Indeed the common split form depends only on \(v\). The two
last-grade signs in \eqref{calc:99h} coincide even if the two
breaks differ. The norm characters themselves remain separate. For a
dominating scalar translate the same calculation stops above
the last grade, as shown in \eqref{calc:101w}.

Return now to the primitive quartic and odd ramified test of
\eqref{calc:31}. The following elimination is independent
of the variation of the trace.

\proofstep{4}{Test upper block in both depth orders}\hypertarget{proofstep:3446483}{} 

Assume that \(\beta\) and \(c\) have distinct normalized valuations, and write
\begin{equation*}
\fitmath{.987\linewidth}{p=\Tr_{H/F}c,\quad v=N_{H/F}c,\quad
E_i=e_{i,D/F}(\beta),\quad n=E_4,\quad
P(X)=X^4-E_1X^3+E_2X^2-E_3X+n.}
\end{equation*}
Let \(j\) be the test break, so \(j\le2e\) and
\(v_F(p)\ge v_F(c)+j/2\).
The exact linearization \(P(-c)=h_0+h_1c\) is
\begin{equation}\label{calc:99l}
\fitmath{.86\linewidth}{\begin{aligned}
h_0&=n-E_2v-E_1pv+v^2-p^2v,\\
h_1&=E_3+pE_2+(p^2-v)E_1+p^3-2pv .
\end{aligned}}
\end{equation}
If \(h_1=0\), there is no test upper block. Otherwise write
\(A=h_0/h_1\) from now on. This is the upper endpoint coefficient,
independent of the notation for the square class in Step~2.
We prove the exact congruence
\begin{equation}\label{calc:99m}
\fitmath{.86\linewidth}{\begin{aligned}
&-q_M(X)+U^+_{A,H}(z,f)
 -\Tr_H(cz^2)
 +\Tr_H(cz\Tr_{E/H}X)\\
&\hspace{26mm}\simeq -q_M\perp U^+_{A,H}.
\end{aligned}}
\end{equation}
No lower bound such as \(v_F(c/A)>j/2\) is required.
Here \(q_M=\Tr_D(\beta N_{E/D})+\Tr_H(c e_{2,E/H})\), all traces are raw, and \(U^+_{A,H}\) retains the two ground rows.
This statement concerns the whole displayed joint and test block. A comparison in the presence of additional couplings also needs their resulting Schur correction.

\proofstep{5}{Exact Schur calculation}\hypertarget{proofstep:3447853}{} 

For \(f=(f_1,f_2)\in F^2\), one has
\begin{equation*}
\fitmath{.987\linewidth}{U^+_{A,H}(z,f)
=A N_H z-A(f_1-\Tr_Hz)(f_2-\Tr_Hz).}
\end{equation*}
The ground hyperbolic plane splits from both sides, with no additional couplings to \(f\).

We use \(r=\Tr_{E/H}\), \(i:H\hookrightarrow E\), and let \(\tau\) be the involution of \(E/D\), restricting to the involution of \(H/F\).
Under the convention \(q(X)=\tfrac12\langle BX,X\rangle\), the polar of \(q_M\) is
\begin{equation*}
\fitmath{.987\linewidth}{M=\beta\tau+c(ir-1)=L+i c r,\qquad
L=\beta\tau-c,\qquad
L^{-1}=\frac{\beta\tau+\bar c}{\beta^2-v}.}
\end{equation*}
The inverse follows by direct multiplication, using \(\tau c=\bar c\tau\) as operators.
Define the ground coefficients
\begin{equation*}
\fitmath{.987\linewidth}{U=1+v\Tr_D\frac1{\beta^2-v},
\quad V=\Tr_D\frac{\beta}{\beta^2-v},
\quad \Delta=U^2-v V^2.}
\end{equation*}
Then
\begin{equation*}
\fitmath{.987\linewidth}{1+c rL^{-1}i=U+V c\tau,
\qquad
(1+c rL^{-1}i)^{-1}=(U-V c\tau)/\Delta.}
\end{equation*}
Since \(v_F\beta\ne v_Fc\), \(U\) is congruent to either \(1\) or \(-3\) modulo the maximal ideal, and \(v_F(Vc)>0\).
Thus \(\Delta\) is a unit, and all displayed inverses exist.

The joint polar in \eqref{calc:99m} is \(-M\), and the cross column is \(ic\).
After eliminating the joint block the remaining H polar is
\begin{equation}\label{calc:99n}
\fitmath{.86\linewidth}{\begin{aligned}
B_{\rm eff}
&=A\tau-2c+c r M^{-1}i c\\
&=A\tau-c-(1+c rL^{-1}i)^{-1}c\\
&=(A+vV/\Delta)\tau-(1+U/\Delta)c.
\end{aligned}}
\end{equation}
The sign of the Schur correction is positive because the eliminated block is \(-M\).
More generally, with a further linear term \(\Tr_E(XY)\)
the completed square contributes
\[
 \tfrac12\Tr_E(YM^{-1}Y)+\Tr_H(z\, c r M^{-1}Y)
\]
in addition to the binary with polar \eqref{calc:99n}.
Thus the mixed term must be retained until this binary has
also been completed.

\proofstep{6}{Exact normalized coefficients}\hypertarget{proofstep:3449660}{} 

Work over the quadratic étale algebra \(J=F[\eta]/(\eta^2-v)\), extending the normalized valuation on each component.
Define
\begin{equation*}
\fitmath{.987\linewidth}{R(X)=P(X)-XP'(X),\qquad
K(\eta)=-P'(\eta)/R(\eta)=k_0+k_1\eta.}
\end{equation*}
Indeed
\begin{equation*}
\fitmath{.987\linewidth}{U+\eta V=1+\eta\Tr_D(\beta-\eta)^{-1}
=R(\eta)/P(\eta),}
\end{equation*}
so
\begin{equation*}
\fitmath{.987\linewidth}{1-\eta K(\eta)=P(\eta)/R(\eta)
=(U-\eta V)/\Delta .}
\end{equation*}
It follows that
\begin{equation*}
\fitmath{.86\linewidth}{k_0=V/\Delta,\qquad vk_1=1-U/\Delta.}
\end{equation*}
Let
\begin{equation*}
\fitmath{.987\linewidth}{m=\begin{cases}
n,&v_F\beta<v_Fc,\\
v^2,&v_F\beta>v_Fc.
\end{cases}}
\end{equation*}
Put
\begin{equation*}
\fitmath{.987\linewidth}{x=vE_2/m,\quad y=v^2/m,\quad z_0=\eta E_3/m,\quad w=\eta^3 E_1/m,
\quad q=p/\eta,}
\end{equation*}

\(d=n/m-x-3y,\qquad C_1=z_0+3w,\qquad F_0=x+2y.\)
In both depth orders, \(x,z_0,w\) have strictly positive order, \(q\) has order at least \(j/2\), and \(d\) is a unit.
For beta-leading coefficients \(n/m=1\) and \(y\) has positive valuation.
For c-leading coefficients \(y=1\) and \(n/m\) has positive valuation.
Thus \(F_0\) has positive order in both cases, including when \(y=1\).

The exact equations are
\begin{equation*}
\fitmath{.987\linewidth}{\frac{R(\eta)}m=d+2w,\qquad
\frac{-\eta P'(\eta)}m=C_1-2F_0.}
\end{equation*}
Multiplying the second ratio by \(d-2w\) separates its odd and even parts in \(\eta\), and yields
\begin{equation}\label{calc:99p}
\fitmath{.86\linewidth}{\eta k_0=\frac{C_1d+4wF_0}{d^2-4w^2},\qquad
\frac{vk_1}{2}=-\frac{F_0d+C_1w}{d^2-4w^2}.}
\end{equation}
In particular both right sides have positive order.
From \eqref{calc:99l} one obtains
\begin{equation}\label{calc:99q}
\fitmath{.86\linewidth}{\frac{h_0}m=d-qw+(4-q^2)y,\qquad
\frac{\eta h_1}m=C_1+qF_0+(q^2-4)(w+qy).}
\end{equation}
Thus \(h_0/m\) is a unit and \(v_F(\eta/A)>0\), as required for an upper endpoint.

\proofstep{7}{Norm class of the effective binary over \(H\)}\hypertarget{proofstep:3451691}{} 

Combining \eqref{calc:99n}--\eqref{calc:99p}, the actual binary is
\begin{equation}\label{calc:99r}
\fitmath{.86\linewidth}{Q_{\rm eff}(z)=A' N_Hz-\Tr_H(d' c z^2),
\qquad
A'=A+vk_0,\qquad d'=1-vk_1/2 .}
\end{equation}
Here \(d'\) is a unit and \(A'/A\) is a principal unit.
The determinant ratio of its polar to that of \(A N_H\) is
\begin{equation*}
\fitmath{.987\linewidth}{(A'/A)^2\left(1-4(d')^2v/(A')^2\right).}
\end{equation*}
The second factor is a square by the strict depth \(2e+2v_F(c/A')>2e\).
It remains to identify the scale of the binary in the norm group of \(H\).

From \eqref{calc:99p},
\begin{equation*}
\fitmath{.987\linewidth}{\eta(k_0+pk_1/2)
=\frac{C_1d+4wF_0-q(F_0d+C_1w)}{d^2-4w^2},}
\end{equation*}
whereas \eqref{calc:99q} gives
\begin{equation*}
\fitmath{.987\linewidth}{\eta/A=\frac{C_1+qF_0+(q^2-4)(w+qy)}
 {d-qw+(4-q^2)y}.}
\end{equation*}
These expressions are congruent modulo terms of normalized order at least \(j\).
Indeed \(q^2,4,2q\) have order at least \(j\).
Modulo that order the first expression is
\(C_1/d-qF_0/d-qC_1w/d^2\).
The second becomes
\(C_1/d+qF_0/d+qC_1w/d^2\), since \((d-qw)^{-1}\) can be truncated after the first correction. The differences are multiples of \(2q\).
This argument applies with \(y=1\) as well as with \(v_F(y)>0\).

Now
\begin{equation*}
\fitmath{.86\linewidth}{\begin{aligned}
Q_{\rm eff}(1)/A-N_H(1-c/A)
&=\frac vA\left(k_0+\frac{pk_1}{2}-\frac1A\right)\\
&=\frac{\eta}A\left[\eta(k_0+pk_1/2)-\eta/A\right].
\end{aligned}}
\end{equation*}
Its valuation is strictly greater than \(j\), because \(\eta/A\) has positive order.
Both terms on the first line are ground units. Their ratio belongs to \(U_F^{j+1}\), which lies in the kernel of the quadratic norm character.
Consequently \(Q_{\rm eff}(1)/A\) is an actual \(H/F\) norm.

The determinant square class and this represented nonzero value determine the binary.
Indeed, after using the vector \(1\) as the first basis vector, the orthogonal complement is the line prescribed by its determinant. Thus
\begin{equation}\label{calc:99t}
\fitmath{.86\linewidth}{Q_{\rm eff}\simeq Q_{\rm eff}(1)N_H\simeq A N_H.}
\end{equation}
This proves \eqref{calc:99m}, in both depth orders, with all original test ground variables retained.

Two estimates useful for further couplings follow directly from \eqref{calc:99r}.
The effective polar is \(A'\tau-2d' c\), with inverse
\(B_{\rm eff}^{-1}=(A'\tau+2d'\bar c)/((A')^2-4(d')^2v).\)
It has order at least \(-v_F(A)\). The norm term has a one-sided lift of order at least \(v_F(A)-j/2\), and the trace-square term has order \(v_F(c)>v_F(A)\).
These are estimates for the effective binary in its actual coordinates, independent of the isometry in \eqref{calc:99t}.
\end{proof}

\chapter{Quadratic tests at odd Swan conductor}\label{ch:odd-high}

We first compare the factors of ramified quadratic tests at high conductor.
The ordinary coefficient defines a field on the compact side,
whereas the parameter supplies a field on the Weil side. We track
the change of the two norm forms under simultaneous interpolation.
The derivative identity then gives the bound needed for smaller
quadratic cores.

\section{Simultaneous interpolation for ramified tests}\label{sec:group-D1.48}\runningguide{Part \thepart\quad\S\thesection\qquad Simultaneous interpolation for ramified tests}

\subsection{Simultaneous interpolation at high conductor}

\begin{proposition}[All odd ramified tests at high conductor]\label{calcs:D1.48}
Let \(D/F\) be totally ramified quartic without a quadratic intermediate field, and let the minimum Swan conductor be odd with \(s>320(e+1)\). For every remaining odd ramified quadratic test without a dominating scalar, the ground-field obstructions of \eqref{calc:45}--\eqref{calc:50} satisfy
\begin{equation}\label{calc:100a}
\fitmath{.86\linewidth}{{[U]=0,\qquad\mathcal R_F=+1.}}
\end{equation}
Thus its full signed local factor agrees with the arithmetic factor.
\end{proposition}
\begin{proof}
We treat every positive gap in both orientations. Dominating scalar translates are treated in Proposition~\ref{calcs:D1.49}.

The key freedom is to choose the signed scalar endpoints so that their rational product has the correct value at the defining element and the correct value and first derivative at the critical element of \eqref{calc:78a}. The derivative is exactly the term produced by the Schur complement. The remaining Hasse symbol is a product of critical-value symbols. The derivative of a Wronskian is divisible by two, and this controls those symbols over the ground field. All extension steps used for descent have odd degree.

\proofstep{1}{Critical-field pencil in both depth orders}\hypertarget{proofstep:3456202}{} 

Let \(B=v_F(\beta)\), \(C=v_F(c)\), \(\delta=|B-C|>0\), \(u=w_D/3\).
We use the trace bounds of \eqref{calc:91b}. Write

\begin{equation*}
\fitmath{.987\linewidth}{p=\Tr_Hc,\quad v=N_Hc,\quad Q(X)=X^2+pX+v,\quad
 P(X)=N_D(X-\beta),\quad R(X)=P(X)-XP'(X).}
\end{equation*}
Take an actual source presentation by ground linear factors,
\begin{equation}\label{calc:100b}
\fitmath{.86\linewidth}{f(X)=g_D\prod_{i=1}^l(X+t_i)^{m_i},\qquad
 m_i=\pm1,\quad t_i\in F,\quad Q(\beta)/f(\beta)\in U_D^{\lceil4u\rceil}.}
\end{equation}
The hypothesis may equally be replaced by an exact norm identity.
List powers as separate occurrences, with independent ordinary scalar
inputs as in \eqref{calc:34}. Zero shifts use only the source input. The test presentation is the exact \(P(-c)=h_0+h_1c\) of \eqref{calc:99l}, with the
upper shift \(a_H=h_0/h_1\) and ground factor \(h_1\) when \(h_1\ne0\);
otherwise use only the ground factor \(h_0\).

Declare \(i\) lower if \(v_F(t_i)>B\), including \(t_i=0\), and upper
if \(v_F(t_i)<B\). There is no equality. Set
\begin{equation*}
\fitmath{.987\linewidth}{M_L=\sum_{\rm lower}m_i,\qquad
 G=g_D\prod_{\rm upper}t_i^{m_i}.}
\end{equation*}
Taking valuations in \eqref{calc:100b} gives \(v_F(G)+M_LB=2\min(B,C)\).
Thus \(M_L\equiv2\bmod4\) when \(B<C\), and \(M_L\equiv0\bmod4\)
when \(B>C\). In particular the signed lower count is even.
The cancellation of the diagonal input counts in \eqref{calc:42} requires only
this parity: the joint \(D\)-count is \(2\) or \(0\) to leading order,
the lower source endpoints contribute \(-M_L\), and the upper ratios
are strictly small. The joint \(H\)-count is \(0\) or \(4\), the test
upper ratio strictly small. Each lower scalar diagonal is a sum of
positive-order ratios; each upper scalar diagonal has its ground count
cancelled by the field trace. Weighted mixed gains are half the
respective positive depth gaps. Thus \eqref{calc:42}
applies at sufficiently high common scalings. We justify the
change of presentation here, since the upper test endpoint
has lower count zero even when the normalized list of
Lemma~\ref{calcs:D1.31} has four lower test occurrences.

Compare the two lists after scaling every input and shift
by \(g\in F^\times\) of sufficiently negative valuation.
Use the window in the proof of Lemma~\ref{calcs:D1.31}
for their union. The possible remainder in \eqref{calc:100b}
is killed by the source correction and is unchanged by scaling.
Thus \eqref{calc:34} gives the same discrepancy for both lists
at every such \(g\), without using a dimension count.
In particular the additive phase in each list is independent
of all offsets. Polarization gives \(SL\subset J\) in the
notation of \eqref{calc:42}, and the strict contraction just
checked gives the self-dual lattice there. This proves the
first two identities of \eqref{calc:42} for the new list.
We do not use the dominant-row cancellation of \eqref{calc:45}
for this list.

Put \(T_K=V_K(1),\ V_E=V_E(1)\), and
\(\lambda(g)=\langle g\rangle-\langle1\rangle\).
The \hyperlink{witt-common-scale}{scaling calculation} in
Proposition~\ref{calcs:D1.17} applies to the formal class
\([\mathcal B-C+C_0]\) of this list. Indeed \(x_D,x_H\) scale
by \(g^2,g^4\), so the even exponents needed for the constant
part are unchanged. The rows scale directly, and \(C,C_0\)
scale by the change of their second variable. The full class
is therefore multiplied by \(\langle g\rangle\).

The original normalized list has virtual dimension zero.
In the new list every upper endpoint has its compensating ground
rows, and there are no lower test rows. Thus the difference has
virtual dimension \(8-4M_L\), which is even.
Represent it by a difference of forms of equal dimension,
adding hyperbolic planes as needed. Its index after scaling
is one for every square class, since all have representatives
of arbitrarily negative valuation. The index product rule
and nondegeneracy of the Hilbert pairing give equal determinants,
and the argument of Proposition~\ref{calcs:D1.17} gives equality
in the Witt group. This proves transport back to the given
coefficients even for the changed counts.

\proofstep{2}{The complete endpoint polynomial}\hypertarget{proofstep:3458477}{} 

We use independent \(D\)-rows \(z_i\) of signs \(-m_i\) and put
\begin{equation*}
\fitmath{.987\linewidth}{Z=\sum_i m_i z_i,\qquad
 W=\frac{Z^2+\sum_i m_i z_i^2}{2}.}
\end{equation*}
The latter is integral: the diagonal coefficient is \((1+m_i)/2\)
and each cross product occurs once with coefficient \(m_i m_k\).
For a lower endpoint \(t_i\), its scalar input contributes
\begin{equation}\label{calc:100c}
\fitmath{.86\linewidth}{m_i t_i e_{2,D/F}(z_i)
       -\frac{1+m_i}{2}\,t_i(\Tr_D z_i)^2.}
\end{equation}
At \(t_i=0\) this is zero. An upper endpoint retains all four ground
variables. Its actual polynomial is
\begin{equation*}
\fitmath{.987\linewidth}{U^{m_i}_{t_i,D}
  =-m_i Q_{D,t_i}(z_i)+m_i\sum_{\nu=1}^4Q_{F,t_i}(f_{i\nu})
      -\tfrac{t_i}{2}
       \left(-\Tr_D z_i+\sum_{\nu=1}^4 f_{i\nu}\right)^2 .}
\end{equation*}
Write \(\mathcal G_{m,t}\) for the pure four-ground quadratic polynomial
with polar \(t(mI-\mathbf1\mathbf1^{\mathsf T})\). Its inverse polar is
\begin{equation*}
\fitmath{.987\linewidth}{t^{-1}\left(mI+\frac{\mathbf1\mathbf1^{\mathsf T}}{1-4m}\right).}
\end{equation*}
Completing its square leaves
\begin{equation}\label{calc:100d}
\fitmath{.86\linewidth}{-\frac{m_i t_i}{2}\Tr_D(z_i^2)
 -\frac{t_i}{2(1-4m_i)}(\Tr_D z_i)^2
 =m_i t_i e_{2,D/F}(z_i)+c_{m_i}t_i(\Tr_D z_i)^2,}
\end{equation}
where \(c_+=-1/3,\ c_-=2/5\). In particular the upper denominator
coefficient is not the negative of the upper numerator coefficient.
All four-ground blocks are retained in the Witt accounting below.

Let \(x\in E\) be the joint coordinate, and \(z_H\) the test upper
coordinate if present. Set
\begin{equation*}
\fitmath{.987\linewidth}{M=\beta\tau+c(\Tr_{E/H}-1),\quad
 q_M(x)=\tfrac12\Tr_E(xMx),\quad Y=\beta Z,}
\end{equation*}
with all field inclusions implicit. The full polynomial after the
ground completions is
\begin{equation}\label{calc:100e}
\fitmath{.86\linewidth}{\begin{aligned}
 &-q_M(x)+\Tr_E(x(Y+c z_H))
      +a_H N_H z_H-\Tr_H(cz_H^2)\\
 &\quad-\Tr_D(\beta W)
         +\sum_i m_i t_i e_{2,D/F}(z_i)
         +\sum_i c_i t_i(\Tr_D z_i)^2 .
\end{aligned}}
\end{equation}
The \(c_i\) are the integral coefficients of \eqref{calc:100c}, \eqref{calc:100d}.
The split-off test ground block is hyperbolic by \eqref{calc:99m}; the four-ground
blocks are the independent \(\mathcal G_{m_i,t_i}\).
The expression \eqref{calc:100e} follows directly from
\(N_{E/D}(1+Tx)\prod(1+Tz_i)^{-m_i}\) at the source input and
\(N_{E/H}(1+Tx)/(1+Tz_H)\) at the test input.

\proofstep{3}{The joint restriction and the critical-field matrix}\hypertarget{proofstep:3461179}{} 

On \(D\), set
\begin{equation*}
\fitmath{.987\linewidth}{T=\iota\Tr_D-I,\quad
 J=T^{-1}=\tfrac13\iota\Tr_D-I,\quad
 A=-Jm_\beta .}
\end{equation*}
We use the field \(K=F[\rho]\) of \eqref{calc:78b}, \(-R(\rho)/3=0\), and its exact
coordinate map \(I_K:f(\rho)\mapsto f(A)1\). The trace weight is
\(\gamma=-9P'(\rho)/R'(\rho)\). The two simultaneous transfer rules are
\begin{equation}\label{calc:100f}
\fitmath{.86\linewidth}{e_{2,D/F}(I_K z)=\tfrac12\Tr_K(\gamma z^2),\qquad
 Q_{D,\beta}(I_K z)=-\tfrac12\Tr_K(\gamma\rho z^2).}
\end{equation}
They include the original half-trace normalization. The inverse and
adjoints of \(T,J\) preserve ideals, while \(A,A^*\) have order \(B\)
and their inverses have order \(-B\).

For \(Y=\beta Z\in D\), define
\(X=(1-A^2/v)^{-1}JY=-(1-A^2/v)^{-1}AZ .\)
The exact restricted inverse is
\begin{equation}\label{calc:100g}
\fitmath{.86\linewidth}{M^{-1}Y=X/c+AX/v .}
\end{equation}
Using \(TA=-m_\beta\) and \(\tau(c^{-1})=c/v\) gives
\(M(X/c+AX/v)=(\beta X+TAX)c/v+T(1-A^2/v)X=Y\).
The source quadratic contribution from completing \(-q_M\) is therefore
\begin{equation*}
\fitmath{.987\linewidth}{Q_1(Z)=\tfrac12\Tr_E(YM^{-1}Y)
       =\frac p{2v}\Tr_D(YX)
                   +\frac1v\Tr_D(YAX).}
\end{equation*}
Since \(Y=-TAZ\), \(A\) is self-adjoint for the \(T\)-pairing. In the
coordinates \eqref{calc:100f}, writing \(\widehat Z=I_K^{-1}Z\), the last expression
is exactly
\begin{equation}\label{calc:100h}
\fitmath{.86\linewidth}{Q_1(Z)=\tfrac12\Tr_K
       \left(\gamma\,\frac{\rho^2(p+2\rho)}{v-\rho^2}
                        \widehat Z^{\,2}\right).}
\end{equation}
Consequently
\begin{equation*}
\fitmath{.987\linewidth}{-\Tr_D(\beta W)
       +\sum_i m_i t_i e_{2,D/F}(z_i)+Q_1(Z)
 =\tfrac12\Tr_K(\gamma\,\widehat z^{\mathsf T}
                               \mathcal C\,\widehat z),}
\end{equation*}
where \(\widehat z_i=I_K^{-1}z_i\), \(m=(m_i)_i\), and
\begin{equation}\label{calc:100i}
\fitmath{.86\linewidth}{{\mathcal C=\diag\bigl(m_i(t_i+\rho)\bigr)
                        +b(\rho)mm^{\mathsf T},\qquad
 b(X)=\frac{XQ(X)}{v-X^2}.
 }}
\end{equation}
The coefficient of the square of the signed sum is
\(\rho+\rho^2(p+2\rho)/(v-\rho^2)=b(\rho)\).
The determinant lemma gives the exact identity
\begin{equation}\label{calc:100j}
\fitmath{.86\linewidth}{{\det_K\mathcal C=
 \left(\prod_i m_i(\rho+t_i)\right)
 \left(1+b(\rho)\frac{f'(\rho)}{f(\rho)}\right).
 }}
\end{equation}
Thus the determinant involves the logarithmic derivative of the
rational function $f$. Its value at $\beta$ alone does not determine
this derivative at $\rho$.

\proofstep{4}{Inverse and lift bounds in the original coordinates}\hypertarget{proofstep:3464009}{} 

No norm-equivalence constant for the change \(I_K\) is necessary.
For all estimates stay on \(D^l\) and put
\begin{equation*}
\fitmath{.987\linewidth}{b_i=\min(B,v_F(t_i)),\qquad
       \mathcal V(z)=\min_i(v_F(z_i)+b_i/2).}
\end{equation*}
The polar of the right side of \eqref{calc:100i}, in the original coordinates,
is the indicated matrix with \(A\) in place of \(\rho\),
followed by \(T\) on each row, since \(TA=-m_\beta\). Each \(A+t_i\) and its inverse has order
\(b_i,-b_i\) respectively; this follows by factoring out the strictly
dominant operator \(A\) or the scalar \(t_i\). Also \(b(A)\) has order
\(B\), and \(b(A)A^{-1}\) equals \(+I\) for \(B>C\), or \(-I\) for
\(B<C\), up to an operator of strictly positive order. This follows
by expanding the rational expression in \eqref{calc:100i}, using
\(v_F(p)\ge C+j/2\).

Hence the operator
\[
 I+b(A)\sum_i m_i(A+t_i)^{-1}-(1\pm M_L)I
\]
has strictly positive order.
The scalar \(1\pm M_L\) is a unit because \(M_L\) is even. The geometric
inverse preserves valuation. The rank-one inverse formula now gives
diagonal inverse entries of order at least \(-b_i\); its correction
in position \(i,k\) has order at least \(B-b_i-b_k\), which is
\(\ge-(b_i+b_k)/2\) since \(b_i,b_k\le B\).
Thus both the polar and its inverse preserve their normalized weighted
orders. These estimates also hold for their raw trace adjoints. In
particular \eqref{calc:100j} is nonzero.

The retained form has a one-sided lift of weighted loss at most \(u/4\)
for both raw orientations. For \(-\Tr_D(\beta W)\) use
the integral polynomial \(W\); for the individual test-independent
terms \(m_i t_i e_2(z_i)\) use the source-pair bound \(u/4\).
For \eqref{calc:100h} the following argument avoids division-by-two losses.
If \(B>C\), expand \((1-A^2/v)^{-1}\) in \(A^2/v\). Since
\(AJ=JA^*\), one obtains
\begin{equation*}
\fitmath{.987\linewidth}{\tfrac12\Tr_D(YX)
    =\sum_{k\ge0}v^{-k}q_J((A^*)^kY),\qquad
 q_J(y)=\tfrac13\bigl(e_{2,D/F}(y)-\Tr_D(y^2)\bigr).}
\end{equation*}
Both lifts converge with increments of order \(2\delta\). As a
quadratic expression in \(Z\), the first term of \(Q_1\) has lift
order at least \(2B-C+j/2-u/4\), and the unhalved term has lift order
at least \(3B-2C\).
If \(B<C\), use instead
\begin{equation*}
\fitmath{.987\linewidth}{X=v A^{-1}(1-vA^{-2})^{-1}Z,\qquad
 \frac p{2v}\Tr_D(YX)
       =-p\sum_{k\ge0} v^k e_{2,D/F}(A^{-k}Z).}
\end{equation*}
The identity follows from \(Y=-TAZ\) and the \(T\)-self-adjointness of
\(A\). Here the first term has lift order at least \(C+j/2-u/4\);
the unhalved term has order at least \(B\). In both orientations the
entire lift of \(Q_1\) has order at least \(B-u/4\) as a polynomial
of \(Z\). This proves the required normalized bound in the original
coordinates since \((b_i+b_k)/2\le B\).

\proofstep{5}{Removal of the residual ground terms}\hypertarget{proofstep:3466990}{} 

First, the source trace ideal gives the uniform gain
\(v_F(\Tr_D y)\ge v_F(y)+3u/4 .\)
Indeed the different \(3u+3\) on the normalized quartic gives the
ceiling of the right side. The adjoint inclusion preserves valuation.
The raw self-adjoint lift of each trace square left in \eqref{calc:100e} therefore
has order at least \(v_F(t_i)+3u/4\), i.e. at least \(3u/4\) after
subtracting its coefficient weight \(b_i\). This is also true for
negative upper factors by \eqref{calc:100d}.

Second, keep the complete test interaction from \eqref{calc:100e}. When that
block exists, the effective test binary after completing \(-q_M\)
is, by \eqref{calc:99r},
\begin{equation*}
\fitmath{.987\linewidth}{Q_{\rm eff}(z_H)=A' N_H z_H-d'\Tr_H(cz_H^2),
 \qquad v_F(A')=v_F(a_H)<C,\quad v_F(d')=0.}
\end{equation*}
Its inverse polar is
\((A'\tau+2d'\bar c)/((A')^2-4(d')^2v)\).
Before applying its isometry with \(a_H N_H\), retain the actual mixed
coefficient
\begin{equation*}
\fitmath{.987\linewidth}{\Tr_E(c z_H M^{-1}Y)=\Tr_H(z_H h_Z),\qquad
 h_Z=\Tr_D X+(c/v)\Tr_D AX
        =H_0+(c/v)H_1 .}
\end{equation*}
In this formula \(H_0,H_1\) are ground-valued linear functions of \(Z\),
not independent arbitrary test coordinates. Completing the binary
adds the exact source polynomial
\begin{equation}\label{calc:100k}
\fitmath{.86\linewidth}{Q_2(Z)=-
 \frac{A'N_H(h_Z)+d'\Tr_H(\bar c h_Z^2)}
              {(A')^2-4(d')^2v}.}
\end{equation}
Set \(D_*=\max(B,C)\) and
\begin{equation*}
\fitmath{.987\linewidth}{x_*=\begin{cases}B,&B>C,\\2C-B,&B<C.\end{cases}}
\end{equation*}
The two geometric expressions for \(X\) show that \(Z\mapsto X\)
and its raw adjoint have order at least \(x_*\). Thus the forward
orders of \(H_0,H_1\) are at least \(x_*+3u/4,\ x_*+B+3u/4\);
their raw adjoints have orders at least \(x_*,x_*+B\).
In particular the forward map to \(h_Z\) has order at least
\(D_*+3u/4\) and its adjoint at least \(D_*\), because
\(\min(x_*,x_*+B-C)=D_*\).

The genuine ground lift
\(N_H(h_Z)=H_0^2+(p/v)H_0H_1+H_1^2/v\)
has order at least \(2D_*+3u/4\) in both orientations. For each
product use one forward map and one adjoint, with
\(v_F(p/v)\ge-C+j/2\). There is no loss \(j/2\) of a test
norm lift on arbitrary test vectors. The direct trace-square lift
of \(\Tr_H(\bar c h_Z^2)\) has order at least
\(C+2D_*+3u/4\). The denominator in \eqref{calc:100k} has order \(2v_F(A')\).
Consequently this entire omitted correction has lift order at least
\(2D_*-v_F(A')+3u/4>B+3u/4 .\)
It is zero if no test upper block is present.

Thus the total omitted error has normalized order at least \(3u/4\)
for both orientations, strictly greater than the base loss \(u/4\).
For clarity, the normalized raw matrix condition is
\(\ord L_{ik}\ge(b_i+b_k)/2+\alpha\). The inverse polar
bound already proved makes \(B_{\rm base}^{-1}L\) of order \(\alpha\)
in \(\mathcal V\), and the same holds for its base-polar adjoint
because that adjoint equals \(B_{\rm base}^{-1}L^*\).
The one-block Newton proof of \eqref{calc:85i}, applied to this weighted space,
therefore removes \emph{all} omitted ground terms by a genuine
\(F\)-isometry. The test binary itself is isometric to \(a_H N_H\)
by \eqref{calc:99t}, so its reference class is restored exactly, including the
previously split test ground plane.

\proofstep{6}{Residual Witt class with all ground blocks}\hypertarget{proofstep:3470493}{} 

The same trace-square estimate for an individual upper reference gives
\begin{equation}\label{calc:100l}
\fitmath{.86\linewidth}{[\mathcal G_{m_i,t_i}]+[m_it_i e_{2,D/F}]
           =[U^{m_i}_{t_i,D}]=-m_i V_D(t_i).}
\end{equation}
Indeed the pure \(m_i t_i e_2\) block has inverse order
\(-v_F(t_i)\) and normalized lift loss \(u/4\), so the extra
term in \eqref{calc:100d} is strictly removable there as well.
For the other equality put \(l=-\Tr_D z+\sum_\nu f_\nu\)
and \(e_0=(1,1,1,1,1)\in D\oplus F^4\).
In the diagonal form \(-m Q_{D,t}+m\sum_\nu Q_{F,t}\)
the vector \(e_0\) is isotropic and its polar pairing is \(mtl\).
Thus the shear \(x\mapsto x-l(x)e_0/(2m)\) supplies exactly the
subtracted square \(t l(x)^2/2\). It is invertible since
\(l(e_0)=0\), for either sign of \(m\).
Define the \(K\)-form
\begin{equation*}
\fitmath{.987\linewidth}{\mathcal D_K=
      \langle\mathcal C\rangle-
                 \mathop{\perp}_{\rm upper}\langle m_i t_i\rangle ,}
\end{equation*}
where \(\langle\mathcal C\rangle\) means the polynomial with
matrix \(\mathcal C\), before the common factor \(\gamma/2\).
Using \eqref{calc:100f} and \eqref{calc:100l}, the residual is
\begin{equation}\label{calc:100m}
\fitmath{.86\linewidth}{{[U]=[-q_M]+\Tr_{K/F}
          \bigl(\langle\gamma/2\rangle\mathcal D_K\bigr)
       -V_E+M_L T_D-\lambda(G)T_D-\lambda(h_0)T_H .
 }}
\end{equation}
For the constants, \eqref{calc:33} gives
\(-V_E+(1+\sum m_i)T_D-V_D(g_D)\) on the source side and
\((1+I)T_H-V_H(g_H)\) on the test side, with \(I=1\) or \(0\)
according to the presence of the test endpoint. The upper reference
classes subtract \(\sum_{\rm upper}m_iV_D(t_i)\) and \(I V_H(a_H)\).
The identity for \(\lambda\) modulo \(I^2\), followed by multiplication
by \(T_D,T_H\in I\), gives \eqref{calc:100m}. The signed lower count is even
and \(2T_D=0\) since \(d_D\) is unramified, so the symbol
\((-1,d_D)_F\) is trivial. Also \(V_E=T_DT_H\).
Indeed the unscaled trace pairings tensor under
\(E=D\otimes_F H\). On subtracting the ground lines
the cross terms vanish by \(2T_D=4T_H=0\), and the factor
\(\langle 1/2\rangle\) acts trivially on the product in \(I^2\).
If \(M_L=0\) in the negative branch, \(G/v\) is a unit and
\(\lambda(G)T_D=\lambda(v)T_D\); if \(M_L=2\) in the positive branch,
\(G\) is a unit and \(\lambda(G)T_D=0\). These simplifications use only
the unramified norm character, not the assertion that a unit is a square.

This proves the critical-field transport and determinant \eqref{calc:100i}--\eqref{calc:100m}
for every positive gap under the endpoint hypotheses. It does
not assert that \(\mathcal D_K\) is hyperbolic or that the remaining
weighted transfer cancels the joint class.

\proofstep{7}{Tame quintic enlargement for the gap-one case}\hypertarget{proofstep:3472671}{} 

Work in the high-conductor range of \eqref{calc:31} for an odd test, with
\(s>320(e+1)\) and \(g=|s-2B_0|\). The following reduction preserves
the actual obstruction and permits a new endpoint presentation over
the enlarged field. In particular, any proof for every primitive
quartic at gaps \(g\ge3\) covers the case \(g=1\) as well.

Choose a uniformizer \(\pi_F\) and put \(T=F(\theta)\), where
\(\theta^5=\pi_F\). This is a totally ramified tame extension of degree
five. We use \(\psi_T=\psi_F\circ\Tr_{T/F}\).
For \(M=D,H,E=DH\) put \(M_T=MT\). Then \(D_T/T\) is again
a primitive quartic extension and \(H_T/T\) is ramified quadratic.
Using the same presentation to compute the two classes, we have
\begin{equation}\label{calc:100n}
\fitmath{.86\linewidth}{\begin{gathered}
 e_T=5e,\quad w_T=5w,\quad j_T=5j,\quad
 s_T=5s,\quad B_{0,T}=5B_0,\quad g_T=5g,\\
 [U_T]=\operatorname{res}_{T/F}[U_F].
\end{gathered}}
\end{equation}
Moreover, \([U_T]\) vanishes if and only if \([U_F]\) does.
By \eqref{calc:47}, each class belongs to the square of the
fundamental ideal.

\proofstep{8}{Fields and differents in the quintic extension}\hypertarget{proofstep:3473824}{}  The Galois closure of \(DH/F\) has degree
dividing \(48\), since the source normal closure has group \(A_4\)
or \(S_4\), and \(H/F\) is quadratic. Coprimality with five gives
linear disjointness from \(T\). Hence the Galois group and its action
on the four source embeddings are unchanged over \(T\). In particular
the quartic has no quadratic intermediate field. If \(M/F\) is one
of the totally ramified fields above and \(n=[M:F]\), the ramification
index of \(M_T/F\) is divisible by \(5\) and by \(n\), and its degree
is \(5n\). Thus \(M_T/T\) is totally ramified of degree \(n\), and
\(M_T/M\) is tame, totally ramified of degree five.

Write \(d_{M/F}\) for the different exponent. Transitivity in the two
towers gives
\begin{equation}\label{calc:100o}
\fitmath{.86\linewidth}{d_{M_T/T}+4n=5d_{M/F}+4,\qquad
 d_{M_T/T}-(n-1)=5\bigl(d_{M/F}-(n-1)\bigr).}
\end{equation}
This proves the assertions for \(w,j\), including the raw trace
conductors \(1-5w\) and \(1-5j\) on \(D_T,H_T\).
The conductor of \(\psi_T\) itself is \(\pp_T\), since the
tame different of \(T/F\) has exponent four. The valuations of the
original \(\beta,c\) in their enlarged fields are \(-5s,-5B_0\).
Both remain odd. All depth inequalities in \eqref{calc:22} scale by five, and
\begin{equation*}
\fitmath{.987\linewidth}{5s>1600(e+1)>320(5e+1),\qquad
 5B_0\ge5(4j+1)>4j_T+1}
\end{equation*}
in the remaining high range. The relevant compact and arithmetic
labels therefore exist over \(T\) by the same local construction as
in \eqref{calc:31} and Proposition~\ref{calcs:D1.17}. In particular the quadratic line ordinary at \(c\)
has Swan \(5B_0-5j\) and induction of odd Swan \(5B_0\). The latter
is irreducible since it is above \(2j_T\) and a reducible quadratic
induction there has even Swan.

\proofstep{9}{Transport of the original presentation}\hypertarget{proofstep:3475627}{}  We use the dimension-zero
normalization of \eqref{calc:33} over \(F\). All ordinary coefficients, shifts,
multiplicities, ground factors, row incidences and depth flags extend
unchanged as elements and integers. Field traces and norms agree with
those over \(T\) on the embedded elements, by scalar extension of the
multiplication maps. In particular the two endpoint factorizations still
give precisely the required norm arguments. Choose the initial presentation of \eqref{calc:33} to its full square depth. A remainder of grade
\(2v_M(2)+1\) acquires grade at least \(2v_{M_T}(2)+5\). More generally
the kernel bounds alone are preserved since
\begin{equation*}
\fitmath{.987\linewidth}{5\lceil4w/3\rceil\ge\lceil4w_T/3\rceil,\qquad
 5(2j+1)\ge 2j_T+1.}
\end{equation*}
The endpoint window of width \(2e\) becomes the required window of
width \(2e_T\).

For completeness the same offsets solve the midpoint condition \eqref{calc:32}.
Take any input over \(M=F,D,H\), write \(a\) for its coefficient,
\(\ell=-v_M(a)\), and let \(u_a\) be an allowed offset. The new cutoff
is \(b=\lfloor5\ell/2\rfloor+1\). For
\(x\in\pp_{M_T}^b\), the tame trace ideal and the valuation of
the second elementary coefficient give
\begin{equation*}
\fitmath{.987\linewidth}{\begin{aligned}
 v_M(\Tr_{M_T/M}x)&\ge
     \lceil b/5\rceil=\lfloor\ell/2\rfloor+1,\\
 v_M(e_{2,M_T/M}(x))&\ge\lceil 2b/5\rceil\ge \ell+1 .
 \end{aligned}}
\end{equation*}
The second inequality follows termwise from the conjugate products.
Thus \(a e_2(x)\in\pp_M\), which is annihilated by the raw
additive character on \(M\). The exact trace identity yields
\begin{equation}\label{calc:100p}
\fitmath{.86\linewidth}{\psi_{M_T}(u_ax-a x^2/2)
 =\psi_M\!\left(u_a\Tr x
        -a(\Tr x)^2/2+a e_2(x)\right)=1 .}
\end{equation}
The restriction of the quartic or quadratic correcting character
itself need not be identified with the new correcting character.
The genuine scalar endpoint comparisons \eqref{calc:34} hold over the still
primitive enlarged field, and \eqref{calc:100p} supplies legitimate choices for
all their offsets. Independence of ordinary labels then identifies
the enlarged computation with the discrepancy over \(T\).

\proofstep{10}{Faithful descent from the quintic extension}\hypertarget{proofstep:3477928}{}  All field trace
pairings and all incidences defining \(C,C_0\) in \eqref{calc:42} extend by
scalars, so
\(U_T=\mathcal B_T-C_T+C_{0,T}=U_F\otimes_F T\)
as virtual forms for the common presentation. Equivalently, in the
normalization of \eqref{calc:45} both norm-product polynomials extend by scalar
extension. An explicit Witt retraction uses the \(F\)-linear map
\(\ell:T\to F\) taking the constant coefficient in the basis
\(1,\theta,\ldots,\theta^4\). The pairing \(\ell(xy)\) is
nondegenerate and its quadratic form has the expansion
\begin{equation*}
\fitmath{.987\linewidth}{\ell\!\left(\left(\sum_{i=0}^4x_i\theta^i\right)^2\right)
   =x_0^2+2\pi_F(x_1x_4+x_2x_3).}
\end{equation*}
Its Witt class is \(\langle1\rangle\). Transfer by \(\ell\) sends
hyperbolic forms to hyperbolic forms and sends the extension of each
ground line back to that line in \(W(F)\). Diagonalizing gives a left
inverse on all of \(W(F)\). Thus a vanishing class over \(T\) implies
vanishing of the original class.

\proofstep{11}{Refactorization over the enlarged ground field}\hypertarget{proofstep:3478953}{}  Over \(T\) we have the same primitive action by Step~8.
The signed scalar comparison and Step~1 therefore allow a new
finite presentation there, including changes of lower counts.
For \(g=1\) the new gap is five.

We may also need an unramified extension of degree five for
distinct residue lifts. Again use the original normalized list
for extension of scalars. The Galois closure is disjoint from
this extension by the same degree argument. All heights and
differents are unchanged. The trace preserves each midpoint ideal,
and its second elementary coefficient on an element of grade
\(b\) has grade at least \(2b\). Thus \eqref{calc:100p} holds
for this extension as well. For the Witt retraction take the
coefficient of degree four in a power basis with generator
\(\theta\). The pairing of powers is anti-triangular with ones
on the anti-diagonal. The span of \(1,\theta\) is totally
isotropic, and its orthogonal complement contains \(\theta^2\)
of norm one. This again gives a left inverse on Witt classes.
Only after extending the original class do we choose new
endpoints over the larger residue field.

\proofstep{12}{Split interpolation at source and critical fields}\hypertarget{proofstep:3480141}{} 

Assume a primitive quartic odd-test input with
\begin{equation*}
\fitmath{.987\linewidth}{g=|s-2B_0|\ge3,\quad
B=v_F(\beta),\quad C=v_F(c),\quad
\delta=|B-C|=g/4.}
\end{equation*}
Write
\begin{equation*}
\fitmath{.987\linewidth}{P(X)=N_D(X-\beta),\quad Q(X)=X^2+pX+v,\quad
p=\Tr_Hc,\quad v=N_Hc,\quad R(X)=P(X)-XP'(X).}
\end{equation*}
The critical field \(K=F[\rho]\) of \eqref{calc:78a} has defining polynomial \(-R/3\).
Every root of \(P\) and \(R\) has valuation \(B\), an odd quarter, whereas \(C\) is a nonintegral half.

If needed use the unramified enlargement of Step~11. Its
residue field has at least \(2^5\) elements, enough to choose
twelve distinct nonzero residues.

\proofstep{13}{Coordinates for the two depth orders}\hypertarget{proofstep:3481610}{} 

For \(B<C\), choose \(t\in F^\times\) with \(v_Ft=C-1/2\) and set
\begin{equation*}
\fitmath{.86\linewidth}{Y=t/X,\qquad Q_0(Y)=Q(X)/X^2=1+(p/t)Y+(v/t^2)Y^2.}
\end{equation*}
For \(B>C\), choose \(t\in F^\times\) with \(v_Ft=C+1/2\) and set
\begin{equation*}
\fitmath{.86\linewidth}{Y=X/t,\qquad Q_0(Y)=Q(X)/v=1+(pt/v)Y+(t^2/v)Y^2.}
\end{equation*}
Both choices are possible because \(C\) is an odd half.
In either row,
\begin{equation*}
\fitmath{.987\linewidth}{Q_0(Y)\in1+\pp_F Y\OO_F[Y],
\qquad v_F(Y(\xi))=\delta-1/2>0}
\end{equation*}
for every root \(\xi\) of \(P R\).
Indeed the quadratic coefficient has valuation exactly one and the linear coefficient has valuation at least \((1+j)/2\ge1\).

Let \(\mathcal P(Y)\) and \(\mathcal R(Y)\) be the monic minimal polynomials of \(Y(\beta)\) and \(Y(\rho)\).
Explicitly, for \(Y=t/X\) take the monic normalizations of
\(Y^4 P(t/Y)\) and \(Y^4 R(t/Y)\).
For \(Y=X/t\) take the monic normalizations of \(P(tY), R(tY)\).
Each is integral and reduces to \(Y^4\), since all four roots have positive valuation.
The monic degree-twelve polynomial
\(\mathcal M(Y)=\mathcal P(Y)\mathcal R(Y)^2\)
therefore reduces to \(Y^{12}\).

\proofstep{14}{An exact étale coordinate computation}\hypertarget{proofstep:3482832}{} 

Take twelve distinct nonzero residues and lift them to units \(s_1,\ldots,s_{12}\in\OO_F^\times\).
Put
\begin{equation*}
\fitmath{.987\linewidth}{D(Y)=\prod_{i=1}^{12}(1+s_iY),\qquad
N_{\mathbf x}(Y)=\prod_{i=1}^{12}(1+(s_i+x_i)Y).}
\end{equation*}
The constant terms agree, so the following quotient is polynomial:
\begin{equation}\label{calc:100s}
\fitmath{.86\linewidth}{\Phi(\mathbf x)=
\left[\frac{N_{\mathbf x}(Y)-Q_0(Y)D(Y)}{Y}
\right]\pmod{\mathcal M(Y)}
\in \OO_F[Y]/(\mathcal M).}
\end{equation}
At \(\mathbf x=0\), all twelve coefficients of \(\Phi\) belong to the maximal ideal.
The \(i\)-th Jacobian column there is
\(D(Y)/(1+s_iY)\).
Modulo the maximal ideal, multiplication by \(D(Y)\) is invertible in \(k_F[Y]/Y^{12}\).
After dividing the columns by this common unit, their coefficient matrix is
\begin{equation*}
\fitmath{.987\linewidth}{\begin{aligned}\left((-s_i)^k\right)_{\substack{0\le k\le11\\1\le i\le12}},\end{aligned}}
\end{equation*}
a Vandermonde matrix on distinct residues. It is invertible.
Multivariable Hensel lifting gives a unique
\(\mathbf x\in(\pp_F)^{\times 12}\) satisfying \(\Phi(\mathbf x)=0\),
where the exponent denotes a Cartesian product. Individual
coordinates may be zero.

Since the polynomial on the numerator of \eqref{calc:100s} has degree at most fourteen,
there is an explicit polynomial \(G\in\OO_F[Y]\) of degree at most one such that
\begin{equation}\label{calc:100t}
\fitmath{.86\linewidth}{{\displaystyle
N_{\mathbf x}(Y)-Q_0(Y)D(Y)=Y\mathcal P(Y)\mathcal R(Y)^2G(Y).}}
\end{equation}
All denominator factors are units at the integral elements \(Y(\beta)\) and \(Y(\rho)\).
Therefore
\(L(Y)=N_{\mathbf x}(Y)/D(Y)\)
equals \(Q_0(Y)\) at both elements and has the same first derivative as \(Q_0\) at \(Y(\rho)\).
The derivative assertion follows by differentiating the double \(\mathcal R\)-factor in \eqref{calc:100t} over the characteristic-zero ground field.
The chain rule gives equality of the derivatives with respect
to \(X\) at \(\rho\) in either orientation. At \(\beta\) only
the value is prescribed.

\proofstep{15}{Source endpoints and the critical derivative}\hypertarget{proofstep:3484874}{} 

For \(B<C\), use
\begin{equation}\label{calc:100u}
\fitmath{.86\linewidth}{f(X)=X^2\,L(t/X)=X^2
\prod_i\frac{X+t(s_i+x_i)}{X+t s_i}.}
\end{equation}
These are all lower source endpoints. Include the two copies at zero, and retain every signed row and its scalar input.
All nonzero scalar shifts have valuation \(C-1/2>B\), with gap \(\delta-1/2>0\).
Their signed multiplicity is zero in the product, so the total lower multiplicity is two.

For \(B>C\), use
\begin{equation}\label{calc:100v}
\fitmath{.86\linewidth}{f(X)=v\,L(X/t)
=v\prod_i\frac{1+(s_i+x_i)X/t}{1+s_iX/t}.}
\end{equation}
All factors here are upper source endpoints. Their unnormalized shifts are \(t/(s_i+x_i)\) and \(t/s_i\), of valuation \(C+1/2<B\), with positive gap \(\delta-1/2\).
Their signed multiplicity is zero. Their signed product of leading scalar factors combines with the ground factor so that \(f(0)=v\).
Retain the corresponding signed ground rows, as required by \eqref{calc:34}.
An exact opposite pair may of course be omitted, and the generic presentation can keep independent offsets by the scalar endpoint law.

In both cases \(f(\beta)=Q(\beta)\) exactly. Put
\begin{equation*}
\fitmath{.987\linewidth}{a(X)=f(X)/Q(X),\qquad
\Theta(X)=1+X\frac{a'(X)}{a(X)} .}
\end{equation*}
The joint interpolation gives
\begin{equation*}
\fitmath{.86\linewidth}{{\qquad a(\beta)=a(\rho)=1,\qquad
a'(\rho)=0,\qquad\Theta(\rho)=1.\qquad}}
\end{equation*}
In particular the remaining derivative-weighted line
\(\langle\rho\Theta(\rho)\rangle\) is literally \(\langle\rho\rangle\).
Equivalently \((Xa(X))'|_{X=\rho}=1\).

The construction is valid for every positive gap \(g\ge3\) in either depth order. It makes no assertion at gap one, where the coordinate above has negative root valuation and the reduced Vandermonde calculation does not apply.

\proofstep{16}{Vanishing of the critical-field symbol by reciprocity}\hypertarget{proofstep:3486829}{} 

This section uses the complete matrix \eqref{calc:100i} and its constant formula \eqref{calc:100m}. It applies to either depth ordering once the interpolating source presentation has been constructed. All calculations are over the field carrying the interpolating data. Any auxiliary odd-degree extension used to construct those data is removed by the separate descent argument.

Write
\begin{equation*}
\fitmath{.987\linewidth}{Q(X)=X^2+pX+v,\qquad
 P(X)=N_{D/F}(X-\beta),\qquad R(X)=P(X)-XP'(X),
 \qquad K=F[\rho],\quad R(\rho)=0.}
\end{equation*}
Thus
\begin{equation*}
\fitmath{.987\linewidth}{R(X)=n-E_2X^2+2E_1X^3-3X^4,\qquad
 E_i=e_{i,D/F}(\beta),\quad n=N_D\beta.}
\end{equation*}
Put \(B=v_F(\beta)\), \(C=v_F(c)\), so \(v_F(v)=2C\) and \(v_F(\rho)=B\). We use \(\lambda_L(d)=\langle d\rangle-\langle1\rangle\) in the local Witt ring of a field \(L\). An integer multiple of a Witt class denotes the sum with its signed multiplicity.

\proofstep{17}{Normalization in both orientations}\hypertarget{proofstep:3487854}{} 

The source presentation \(f\) satisfies
\begin{equation}\label{calc:100x}
\fitmath{.86\linewidth}{f(\rho)=Q(\rho),\qquad f'(\rho)=Q'(\rho).}
\end{equation}
The value at \(\beta\) supplies the correction-character argument in \eqref{calc:100b}. For \(B<C\), let \(x=\rho\) and put
\begin{equation*}
\fitmath{.987\linewidth}{R_*(X)=R(X),\qquad f(X)=X^2\prod_i(1+a_i/X)^{m_i}.}
\end{equation*}
For \(B>C\), let \(x=v/\rho\) and put
\begin{equation*}
\fitmath{.987\linewidth}{R_*(X)=X^4 R(v/X),\qquad f(Z)=v\prod_i(1+a_iZ/v)^{m_i}.}
\end{equation*}
Write \(t_0\) for the scale of \eqref{calc:100u} or \eqref{calc:100v}.
In the normalized list use \(t=t_0\) for \(B<C\) and \(t=v/t_0\)
for \(B>C\). Indeed the upper shift \(t_0/u_i\) contributes
\(1+u_i Z/t_0=1+(v/t_0)u_i Z/v\). Thus in both lists
\(v_F(t)-v_F(x)=\delta-1/2>0\).
The nonzero parameters in either normalized list have signs \(m_i=1\) or \(-1\) and occur in pairs
\begin{equation*}
\fitmath{.987\linewidth}{a_i=t\,u_i,\qquad a_{i+r}=t\,s_i,\qquad
    m_i=1,\quad m_{i+r}=-1,\qquad 1\le i\le r,}
\end{equation*}
where \(v_F(t)>v_F(x)\), \(u_i\equiv s_i\pmod{\pp_F}\), and the \(s_i\) are units with pairwise distinct residues. Equal opposite pairs are cancelled before the presentation is chosen, so \(u_i\ne s_i\) in the retained list. In particular all nonzero numerator and denominator roots are simple and distinct. This choice is made in the rational product before assigning
any scalar inputs, so every retained occurrence has its own row.

For both orientations set
\begin{equation*}
\fitmath{.987\linewidth}{G(X)=\frac{R_*(X)}{R_*(0)},\qquad
 \Psi(X)=X\prod_i(1+a_i/X)^{m_i},\qquad
 U=\prod_i(1+a_i/x)^{m_i},\qquad W=1-v/x^2.}
\end{equation*}
These two normalizations have the same interpolation consequences
\begin{equation}\label{calc:100y}
\fitmath{.86\linewidth}{{\qquad
 G(0)=1,\quad G(x)=0,\quad
 \Psi(x)=xU=x+p+v/x,\qquad \Psi'(x)=W .
 \qquad}}
\end{equation}
Indeed in the first orientation \(\Psi(X)=f(X)/X\). In the second,
\(\Psi(X)=X f(v/X)/v\), and \(X Q(v/X)/v=X+p+v/X\). The chain rule gives \eqref{calc:100y} from both equations in \eqref{calc:100x}. The field \(K=F[x]\) is unchanged by inversion. The polynomial \(G\) has degree four and simple roots, each of valuation \(v_F(x)\). The four roots have odd quarter-integral valuation, whereas \(v_F(v)/2=C\) is an odd half, so \(W\ne0\). Since \(v_F(t)>v_F(x)\), the displayed factors are units at \(x\). In particular \(U\ne0\) and \(G\) is coprime to the numerator and denominator of \(\Psi\) and to the numerator of \(\Psi'\).

Write
\begin{equation*}
\fitmath{.987\linewidth}{w_i=1+a_i/x,\qquad S=\sum_i m_i\lambda_K(w_i).}
\end{equation*}
We first compare the exact matrix \eqref{calc:100i} to the split joint form \eqref{calc:99g}. Its rank-one coefficient is \(b=\rho Q(\rho)/(v-\rho^2)\). With \(D_{\rm row}=\diag(m_i(\rho+t_i))\), including the two zero shifts in the quartic-leading case, completing the two blocks of the bordered matrix gives
\begin{equation*}
\fitmath{.987\linewidth}{[\mathcal C]=[D_{\rm row}]+\langle b\rangle
          -\left\langle b\left(1+b f'(\rho)/f(\rho)\right)\right\rangle.}
\end{equation*}
Here the actual logarithmic derivative is \(\sum_i m_i/(\rho+t_i)\). By \eqref{calc:100x},
\begin{equation*}
\fitmath{.987\linewidth}{1+b f'(\rho)/f(\rho)=\frac{Q(\rho)}{v-\rho^2},\qquad
 b\left(1+b f'(\rho)/f(\rho)\right)
      =\rho\left(\frac{Q(\rho)}{v-\rho^2}\right)^2.}
\end{equation*}
The last line of the bordered identity is therefore \(-\langle\rho\rangle\).

If \(B<C\), all the nonzero shifts are lower, with \(t_i=a_i\), and the two zero shifts have positive multiplicity. The signed sum over the nonzero shifts is zero. Since \(b/\rho=-U/W\), formula \eqref{calc:100m} uses the following precise class:
\begin{equation}\label{calc:100z}
\fitmath{.86\linewidth}{\mathcal D_K=\langle\rho\rangle
                                  \bigl(S-\lambda_K(U/W)\bigr).}
\end{equation}
If \(B>C\), all the shifts are upper, with \(t_i=v/a_i\). In \eqref{calc:100m} the upper reference lines have already been subtracted. Each remaining diagonal contribution is
\begin{equation*}
\fitmath{.987\linewidth}{m_i\langle t_i\rangle\lambda_K(1+\rho/t_i)
       =m_i\langle-\rho\rangle\lambda_K(w_i).}
\end{equation*}
Indeed \((-\rho/t_i,1+\rho/t_i)_K=1\) by Steinberg, so the product of the two corresponding rank-zero one-fold classes vanishes in \(I^2(K)\). Here \(b/\rho=U/W\), with \(x=v/\rho\). The normalized class is
\begin{equation}\label{calc:100aa}
\fitmath{.86\linewidth}{\mathcal D_K=\langle-\rho\rangle
                                   \bigl(S-\lambda_K(U/W)\bigr).}
\end{equation}
These formulas account for denominator signs individually. There is no identification of two independent scalar rows.

We use the split joint polynomial with \(c_1=1,\ c_2=v\). The simultaneous trace coordinates in \eqref{calc:100f} put it over \(K\) in the binary form with matrix
\begin{equation*}
\fitmath{.987\linewidth}{\begin{pmatrix}1&-\rho\\-\rho&v\end{pmatrix}.}
\end{equation*}
The common transfer is by the functional \(\Tr_{K/F}((\gamma/2)\,\cdot)\) of \eqref{calc:100f}, including its literal factor \(1/2\). The binary form has class \(\langle1,v-\rho^2\rangle\). The two normalized comparison targets are therefore
\begin{equation}\label{calc:100ab}
\fitmath{.86\linewidth}{\mathcal T_K=
 \begin{cases}
  -\lambda_K(W),&B<C,\\
  \langle v\rangle\lambda_K(W),&B>C.
 \end{cases}}
\end{equation}
In the second line the constant split diagonal \(\langle1,v\rangle\) has been separated. Its ground class is restored below.

\proofstep{18}{The exact pair product in the Witt ring}\hypertarget{proofstep:3493282}{} 

For the signed list set
\begin{equation*}
\fitmath{.987\linewidth}{\mathcal P=
 \sum_{i<k}m_i m_k\lambda_K(w_i)\lambda_K(w_k)
     +\sum_i\binom{m_i}{2}\lambda_K(w_i)^2.}
\end{equation*}
For a negative multiplicity \(-1\), its diagonal coefficient is \(1\), since \(\binom{-1}{2}=1\). The exact local expansion in \(I^3(K)=0\) gives
\begin{equation*}
\fitmath{.987\linewidth}{\lambda_K(U)=S+\mathcal P,\qquad
        \lambda_K(U/W)=\lambda_K(U)+\lambda_K(W)
                               +\lambda_K(U)\lambda_K(W).}
\end{equation*}
In particular \(\mathcal D_K-\mathcal T_K\in I^2(K)\). Substituting in \eqref{calc:100z}--\eqref{calc:100ab} shows that its Clifford sign is the product of the sign of \(\mathcal P\) and the following symbol:
\begin{equation*}
\fitmath{.987\linewidth}{(\rho U,W)_K\ \text{if }B<C,\qquad
 (\rho U/v,W)_K\ \text{if }B>C.}
\end{equation*}
For the second formula, \(-\langle-\rho\rangle\lambda_K(W)= \langle\rho\rangle\lambda_K(W)\), so subtracting
\(\langle v\rangle\lambda_K(W)\) introduces \((\rho/v,W)_K\).
Since \(\rho/v\) and \(x=v/\rho\) have the same square class, the symbol in either case is \((\Psi(x),\Psi'(x))_K\).

For distinct nonzero \(a_i,a_k\), the Steinberg relation on the two affine functions of \(1/x\) gives
\begin{equation*}
\fitmath{.987\linewidth}{(w_i,w_k)_K=
 (G(-a_i),1-a_k/a_i)_F
 (G(-a_k),1-a_i/a_k)_F.}
\end{equation*}
Indeed put \(r=a_k/a_i\). The two entries
\(w_i/(1-1/r)\) and \(w_k/(1-r)\) sum to one.
Expanding their Steinberg symbol leaves the two displayed
cross terms, since the symbol on the two ground entries
is trivial after the degree-four restriction. The norm projection formula uses \(N_{K/F}(w_i)=G(-a_i)\). Also
\((w_i,w_i)_K=(G(-a_i),-1)_F\). Define
\begin{equation*}
\fitmath{.987\linewidth}{F_i=\prod_{k\ne i}(1-a_k/a_i)^{m_k}.}
\end{equation*}
Collecting the pair contributions gives the exact single identity to prove:
\begin{equation}\label{calc:100ac}
\fitmath{.86\linewidth}{{c_K(\mathcal D_K-\mathcal T_K)
   =(\Psi(x),\Psi'(x))_K
      \prod_i\left(G(-a_i),(-1)^{\binom{m_i}{2}}F_i\right)_F .
 }}
\end{equation}
The two zero shifts in the first orientation were already included in \eqref{calc:100z} and are absent from this pair product.

\proofstep{19}{Reciprocity with full multiplicities}\hypertarget{proofstep:3495526}{} 

Consider over \(F(X)\) the three-fold Pfister form
\begin{equation*}
\fitmath{.987\linewidth}{\langle1,-G(X)\rangle\otimes
 \langle1,-\Psi(X)\rangle\otimes
 \langle1,-\Psi'(X)\rangle .}
\end{equation*}
We give the second-residue argument of
\cite[\S4, Theorem~4.1]{Scharlau72} here with the transfer
functionals specified. At a finite monic prime \(P\) take
uniformizer \(P\) and transfer by
\(z\mapsto\Tr(z/P'(\alpha))\), with \(\alpha=X\bmod P\).
The sum of the transferred second residues equals the second
residue at \(1/X\) in the ground Witt group. Indeed by
diagonalization it suffices to take a line \(\langle c f\rangle\)
with \(c\in F^\times\) and \(f\) monic squarefree, removing
squares of rational functions. For \(P\mid f\) its residue
is \(\langle c(f/P)(\alpha)\rangle\). After transfer the
coefficient inside the trace differs from \(c/f'(\alpha)\)
by the square of \((f/P)(\alpha)\). Thus the sum is the
trace form at \(c/f'\) on \(F[X]/(f)\). In degree \(d>0\)
its pairing extracts \(c\) times the coefficient of
\(X^{d-1}\) in the product modulo \(f\). The first
\(\lfloor d/2\rfloor\) powers starting with \(1\) are
totally isotropic. For odd \(d\) the middle power
\(X^{(d-1)/2}\) is orthogonal to them and has norm \(c\).
This gives zero in even degree and \(\langle c\rangle\)
in odd degree, exactly the residue at infinity. Constant
lines contribute nothing at either end.

In this application each nonzero residue belongs to \(I^2\) of its residue field. If exactly one entry has odd order and the other two have even order, remove even powers of the local uniformizer. The second residue is a scalar multiple of the two-fold Pfister form on the remaining units. Its Clifford sign is their Hilbert symbol. If all three orders are even, the residue vanishes. At a point where one entry is a square unit in the completion the form is hyperbolic and its residue also vanishes. This suffices for all points used here.

We give the transfer justification for the product of the residue signs. For every finite extension \(L/F\) of dyadic fields, trace transfer maps \(I^2(L)\) into \(I^2(F)\), by the same determinant calculation preceding \eqref{calc:99d}. In fact, for even dimension \(r\), the trace determinant is \(d_{L/F}^rN(\det A)\), and the signed determinants agree after taking the norm, since the difference of the sign exponents is even. Both local \(I^2\) groups have order two. For a totally ramified extension the projection formula on \(\lambda_F(d)\lambda_L(z)\), with \(d\) the unramified nonsquare class and \(z\) an \(L\)-uniformizer, gives the nontrivial ground sign \((d,Nz)_F\). For an unramified extension take instead a ground uniformizer \(\varpi_F\) and \(d_L=1+4w\), where the residue of \(w\) has absolute trace one. The norm satisfies
\begin{equation*}
\fitmath{.987\linewidth}{N_{L/F}(1+4w)\equiv1+4\Tr_{L/F}w
                           \pmod{\pp_F^{2e+1}}.}
\end{equation*}
The residue trace of \(\Tr_{L/F}w\) has absolute trace one, so this norm represents the ground unramified nonsquare class by the Artin--Schreier criterion. The projection formula on \(\lambda_F(\varpi_F)\lambda_L(d_L)\) proves nontriviality in this case too. Factor a general extension through its maximal unramified subextension and use transitivity. Thus transfer preserves the Clifford sign on \(I^2\) for every residue extension. Every nonzero ground-linear transfer functional is a scalar-weighted trace in characteristic zero, and a scalar weight acts trivially on \(I^2(L)\) because \(I^3(L)=0\). This also handles the coefficient functionals in Scharlau reciprocity. The product of all the second-residue signs is consequently one.

At the irreducible factor \(G\), the sign is
\((\Psi(x),\Psi'(x))_K\).
At a simple numerator root \(-a_i\) one has
\(\Psi(X)=(X+a_i)F_i+\text{higher terms},\)
so the sign is \((G(-a_i),F_i)_F\).
At a simple denominator root \(-a_i\), the two expansions begin with
\begin{equation*}
\fitmath{.987\linewidth}{\Psi(X)=\frac{a_i^2F_i}{X+a_i}+\cdots,\qquad
 \Psi'(X)=-\frac{a_i^2F_i}{(X+a_i)^2}+\cdots .}
\end{equation*}
The derivative has even order \(-2\), and its leading unit contributes the sign \((G(-a_i),-F_i)_F\). This is exactly the additional diagonal symbol for \(m_i=-1\) in \eqref{calc:100ac}.

At \(X=0\) the entry \(G\) has residue \(1\) and is a square unit in the completion. At infinity \(\Psi(X)=X+O(1)\) and \(\Psi'(X)=1+O(X^{-2})\), so the derivative is a square unit there. These points contribute one. All remaining contributions come from the finite critical points \(\xi\) of \(\Psi\), counted as closed points with their derivative multiplicities. A critical point of multiplicity \(m\) contributes
\((G(\xi),\Psi(\xi))_{F(\xi)}^m\).
No such point is a zero or pole of \(\Psi\), because all the finite zeros and poles are simple. Thus
\begin{equation}\label{calc:100ad}
\fitmath{.86\linewidth}{{c_K(\mathcal D_K-\mathcal T_K)
       =\prod_{\xi:\,\Psi'(\xi)=0}
            (G(\xi),\Psi(\xi))_{F(\xi)}^{\ord_\xi\Psi'}.
 }}
\end{equation}
This is also the tame-symbol reciprocity identity for \(\{G,\Psi,\Psi'\}\) with mod-two coefficients. The second-residue proof specifies the transfer, signs, and multiplicities.

\proofstep{20}{Each critical pair contributes one}\hypertarget{proofstep:3499781}{} 

Scale \(X=tY\). Then
\begin{equation*}
\fitmath{.987\linewidth}{\Psi(tY)=t\,\phi(Y),\qquad
 \phi(Y)=\frac{A(Y)}{D(Y)},\qquad
 A(Y)=Y\prod_{i=1}^r(Y+u_i),\quad D(Y)=\prod_{i=1}^r(Y+s_i).}
\end{equation*}
Define the monic Wronskian polynomial
\(\mathcal W(Y)=A'(Y)D(Y)-A(Y)D'(Y).\)
Its degree is \(2r\), and \(A,D\) are coprime. If \(r=0\), then \(\Psi'=1\) and the product in \eqref{calc:100ad} is empty. Otherwise the reductions \(A\equiv YD\pmod{\pp_F}\) and \(D\bmod\pp_F\) separable give
\begin{equation*}
\fitmath{.987\linewidth}{\mathcal W\bmod\pp_F
       =\prod_{i=1}^r(Y+\bar s_i)^2.}
\end{equation*}
The coprime Hensel factors of \(\mathcal W\) are monic quadratics
\begin{equation}\label{calc:100ae}
\fitmath{.86\linewidth}{W_i(Y)=Y^2+2b_iY+d_i,\qquad
             b_i\in\OO_F,\quad d_i\in\OO_F^\times .}
\end{equation}
Here the assertion that the linear coefficient is divisible by \(2\) holds even when \(e>1\). Indeed
\(\mathcal W'=A''D-AD''\) is zero modulo \(2\). The \(W_i\) are pairwise comaximal over \(\OO_F\) because their reductions are coprime, hence also over \(\OO_F/(2)\). Reducing the differentiated product modulo \(2\) and \(W_i\) gives \(W_i'=0\) in that quotient. The derivative has degree less than two and \(W_i\) is monic. Hence \(W_i'\) is the zero polynomial modulo \(2\), which proves \eqref{calc:100ae}.

A repeated-root quadratic \(W_i\) contributes one in \eqref{calc:100ad}, since its rational critical point has even multiplicity. For a separable quadratic, use the quadratic étale algebra
\(L_i=F[Y]/(W_i),\qquad z=Y\bmod W_i .\)
All equalities and valuations over a split algebra are interpreted componentwise. Its integral order \(\OO_F[z]\) is free on \(1,z\); maximality is unnecessary. One has
\begin{equation*}
\fitmath{.987\linewidth}{\Tr_{L_i/F}z=-2b_i,\quad
 N_{L_i/F}z=d_i,\quad z^2=-d_i-2b_i z .}
\end{equation*}
In particular \(z\) is a unit, \(z^2\) is a ground element modulo \(2\), and \(z^4\equiv d_i^2\pmod{4\OO_F[z]}\).

We need the following two consequences of the specific polynomials in the problem:
\begin{equation}\label{calc:100af}
\fitmath{.86\linewidth}{{G(tz)=g_i(1+2h_i z),\qquad
      \phi(z)=a_i'(1+2k_i z),\quad
      g_i,a_i'\in\OO_F^\times,\quad
      h_i\in\pp_F,\quad k_i\in\OO_F .
 }}
\end{equation}
For the first consequence, the quartic-leading polynomial is
\begin{equation*}
\fitmath{.987\linewidth}{G(tY)=1-\frac{E_2t^2}{n}Y^2
          +\frac{2E_1t^3}{n}Y^3-\frac{3t^4}{n}Y^4.}
\end{equation*}
All nonconstant coefficients have positive valuation. The coefficient of \(Y^3\) is in \(2\pp_F\), since \(v_F(t)>B\) and \(v_F(E_1)\ge B+3u/4\). In the test-leading orientation,
\begin{equation*}
\fitmath{.987\linewidth}{G(tY)=1-\frac{2E_1t}{3v}Y
           +\frac{E_2t^2}{3v^2}Y^2
           -\frac{nt^4}{3v^4}Y^4 .}
\end{equation*}
Here \(v_F(t)>2C-B=v_F(x)\). Again every nonconstant coefficient has positive valuation, and the odd-power coefficient is in \(2\pp_F\). These bounds follow directly from \eqref{calc:91b} in both orientations. Reducing the even powers by \eqref{calc:100ae} makes the coefficient of \(z\) in \(G(tz)\) belong to \(2\pp_F\), whereas the ground coefficient is a unit. This proves the first part of \eqref{calc:100af}, including its strict extra unit-filtration gain.

For the second consequence, \(D'(z)\) is a unit in the order \(\OO_F[z]\). Its residue at \(-\bar s_i\) is nonzero, and invertibility in the order also follows from the unit resultant of \(D'\) and \(W_i\). The Wronskian equation gives
\begin{equation*}
\fitmath{.987\linewidth}{\phi(z)=\frac{A'(z)}{D'(z)}}
\end{equation*}
in \(L_i\), since \(D(z)\ne0\) at a critical point. This expression proves integrality even though the original denominator \(D(z)\) has positive valuation. The derivatives \(A',D'\) have only even powers modulo \(2\). As \(z^2\equiv-d_i\pmod{2\OO_F[z]}\), both derivatives are ground elements modulo \(2\). Their ratio has the same property. Its residue is \(-\bar s_i\), since
\(\bar A'=\bar D+Y\bar D'\) and \(\bar D(-\bar s_i)=0\). Thus its ground coefficient is a unit and its other coefficient is divisible by \(2\), proving \eqref{calc:100af}.

We finish with the product of the symbols in each quadratic algebra. By \eqref{calc:100ae},
\begin{equation*}
\fitmath{.987\linewidth}{N_{L_i/F}(1+2kz)=1-4kb_i+4k^2d_i
                          \quad(k\in\OO_F).}
\end{equation*}
It follows that the norm of \(1+2h_i z\) is in \(U_F^{2e+1}\), hence square. The norm of \(1+2k_i z\) is in \(1+4\OO_F\), so it is either square or represents the unramified quadratic class. This last assertion follows from the Artin--Schreier criterion for \(1+4w\). Therefore
\begin{equation*}
\fitmath{.987\linewidth}{\begin{aligned}
 (g_i,t a_i')_{L_i}&=1,\\
 (g_i,1+2k_i z)_{L_i}
       &=(g_i,N_{L_i/F}(1+2k_i z))_F=1,\\
 (1+2h_i z,t a_i')_{L_i}
       &=(N_{L_i/F}(1+2h_i z),t a_i')_F=1 .
 \end{aligned}}
\end{equation*}
The first equality uses even-degree restriction, with the two component signs multiplied in the split case. The second uses that \(g_i\) is a ground unit.

The last possible factor is
\((1+2h_i z,1+2k_i z)_{L_i}\). The two increments have extended ground orders strictly above \(e\) and at least \(e\), respectively. Their product has order \(>2e\). For a direct verification, write them as \(x_0,y_0\). Then \(1-x_0y_0\) is a square in each field component, and the two-fold Pfister form for \(1+x_0,1+y_0\) vanishes on
\((\sqrt{1-x_0y_0},1,1,1)\). Thus this factor also equals one. Combining the four factors proves
\begin{equation}\label{calc:100ag}
\fitmath{.86\linewidth}{(G(tz),t\phi(z))_{L_i}=1}
\end{equation}
for every quadratic group of critical points. The notation means the product over the two rational points if \(L_i\) is split, and the single symbol over the degree-two residue field otherwise. Together with the repeated-root case this exhausts \eqref{calc:100ad}.

\proofstep{21}{Weighted transfer and the original constants}\hypertarget{proofstep:3505914}{} 

Equations \eqref{calc:100ac}--\eqref{calc:100ag} prove
\begin{equation}\label{calc:100ah}
\fitmath{.86\linewidth}{{\mathcal D_K=\mathcal T_K\quad
                               \text{in }W(K).}}
\end{equation}
Indeed the difference belongs to \(I^2(K)\), and its Clifford invariant is trivial. This is a Witt identity before the actual transfer, so the factor \(\langle\gamma/2\rangle\) and the trace functional of \eqref{calc:100f} may be applied to both sides without any change of weight.

Let \(q_{\rm sp}\) be the split form of \eqref{calc:99g} with \(c_1=1,c_2=v\), and let
\(q_{\rm diag}=\langle1,v\rangle[e_{2,D/F}]\). Then \eqref{calc:100ab}, \eqref{calc:100f} and \eqref{calc:100ah} give
\begin{equation*}
\fitmath{.987\linewidth}{\Tr_{K/F}\bigl(\langle\gamma/2\rangle\mathcal D_K\bigr)
 =\begin{cases}
     [q_{\rm sp}],&B<C,\\
     [q_{\rm sp}]-[q_{\rm diag}],&B>C.
   \end{cases}}
\end{equation*}
The polar of \(e_{2,D/F}\) relative to the trace pairing is
\(\iota\Tr_D-1\), with eigenvalues \(3,-1,-1,-1\).
Its signed discriminant is therefore \(-3d_D\).
The binary \(\langle1,v\rangle\) has signed discriminant
\(-v\), so their product \(q_{\rm diag}\) lies in \(I^2(F)\)
with Clifford sign
\begin{equation*}
\fitmath{.987\linewidth}{c_F(q_{\rm diag})=(-v,-3d_D)_F
                                  =(-1)^f\Delta_D(v).}
\end{equation*}
Indeed \(v_F(v)\) is odd and \(\Delta_D\) is unramified.
The class \(-3=1+4(-1)\) is square for even residue degree
\(f\) and unramified nonsquare for odd \(f\), by reduction
of \(X^2+X+1\).

We use \eqref{calc:100m} with its constants. The signed lower count \(M_L\) is \(2\) or \(0\), and \(2T_D=0\). The virtual class \(V_E=T_DT_H\) has Clifford sign \(\kappa_{H/F}(d_D)\). The source ground product \(G_{\rm src}\) is a unit in the quartic-leading case and has the valuation of \(v\) in the test-leading case. Accordingly the product \(\lambda(G_{\rm src})T_D\) has sign \(1\) or \(\Delta_D(v)\). The test ground constant \(\lambda(h_0)T_H\) has sign \(\kappa_{H/F}(h_0)\).

Finally the all-gap variation identity \eqref{calc:99h} is
\begin{equation*}
\fitmath{.987\linewidth}{\frac{\gamma(q_M)}{\gamma(q_{\rm sp})}
     =\kappa_{H/F}(d_Dh_0)
       \begin{cases}
          1,&B<C,\\
          (-1)^f,&B>C .
        \end{cases}}
\end{equation*}
In the first orientation the two remaining constant signs multiply to exactly this quotient. In the second, the additional diagonal and source signs multiply to
\begin{equation*}
\fitmath{.987\linewidth}{\bigl((-1)^f\Delta_D(v)\bigr)\Delta_D(v)=(-1)^f.}
\end{equation*}
Thus the signs in \eqref{calc:100m} cancel in both orientations. Equivalently, the joint difference belongs to \(I^2(F)\) by the fixed-norm transfer identity, all remaining products belong to \(I^2(F)\), and their total Clifford invariant is trivial. Hence
\begin{equation}\label{calc:100ai}
\fitmath{.86\linewidth}{{[U]=0,\qquad\mathcal R_F=+1.}}
\end{equation}
The conclusion holds under the stated interpolation and full-matrix hypotheses, with all numerator and denominator rows, both zero shifts in the lower presentation, the upper ground references, the genuine trace weight and all ground norm characters retained.

\proofstep{22}{Descent of the vanishing Witt class}\hypertarget{proofstep:3509005}{}  For \(g\ge3\), make the unramified degree-five enlargement only if required by \eqref{calc:100s}, use \eqref{calc:100u} or \eqref{calc:100v}, and apply \eqref{calc:100ai}. For \(g=1\) first use \eqref{calc:100n} and then the same construction. We use the common presentation for descent, and the independence of presentation for the interpolation. More explicitly, for any presentation the complete class is in \(I^2\) by the determinant comparison, and its index is the intrinsic discrepancy by \eqref{calc:33}--\eqref{calc:45}; the index is injective on \(I^2\). For the upper test presentation this uses the comparison of the two lists in Step~1, including the change in lower multiplicities. Hence the zero class for the new presentation implies the zero class for the transported one. The retractions then give \eqref{calc:100a} over \(F\). In particular equality of the Hasse invariants in \eqref{calc:50} here follows from a ground-field Witt identity.
\end{proof}

\subsection{Completion of the high-conductor comparison}

\begin{proposition}[The complete high-conductor comparison]\label{calcs:D1.49}
Let \(D/F\) be totally ramified quartic without a quadratic intermediate field. At odd minimum Swan conductor \(s>320(e+1)\), the corrected parameter matches every signed rank-one and rank-two local factor over the ground field, including scalar-leading translates of ramified quadratic cores.
\end{proposition}
\begin{proof}
With the obstruction notation of \eqref{calc:45}--\eqref{calc:50}, the remaining assertion is
\begin{equation}\label{calc:101a}
\fitmath{.86\linewidth}{{\mathcal R_F=+1,\qquad [U]=0,\qquad H\simeq H_0.}}
\end{equation}

By \eqref{calc:22}, \eqref{calc:25} and \eqref{calc:100a}, it suffices to treat \(q\) of strictly greater depth than both \(\beta\) and \(c\). Ground translation of \(c\) alone would give the wrong joint quadratic form. The missing norm of the relative trace has rank two and accounts exactly for the change of the ground factor at the test endpoint. The split interpolation then requires two equal upper factors. Their mutual Hilbert symbol cancels with the two critical residues in a single additional residue class.

In the following calculation \([U_{\rm red}]\) denotes the class from the reduced Gaussian presentation after \eqref{calc:86b}. Its Weil index is the intrinsic discrepancy: apply \eqref{calc:42} to that presentation and use the first square completion in the proof of \eqref{calc:45}, retaining the constants in \eqref{calc:33}. This does not require a dominant-row count of zero. For the interpolating list the virtual dimension is eight.
More generally, with signed lower source count \(M_L\) it is
\(8-4M_L\), since the test presentation below has no lower
endpoint. As \(4\mid M_L\), this is a multiple of eight.
Adding or subtracting eight copies of any line leaves the
Witt class and the index unchanged. We conclude for the original, dimension-zero class \(U\) by \eqref{calc:47} and local classification.

\proofstep{1}{Critical-field pencil for scalar-leading tests}\hypertarget{proofstep:3512280}{} 

Work in the high-conductor scalar-leading case of
\eqref{calc:25}, \eqref{calc:31}. Keep \(u=w_D/3\),
\(T_K=V_K(1)\) for \(K=D,H\), and \(V_E=V_E(1)\).
Write
\begin{equation*}
\fitmath{.987\linewidth}{d=q+c,\quad B=v_F(\beta),\quad C=v_F(c),\quad Q_*=v_F(q),
 \qquad B>Q_*,\quad C>Q_*,}
\end{equation*}

\begin{equation*}
\fitmath{.987\linewidth}{\alpha=B-Q_*>0,\qquad \eta=C-Q_*>0,\qquad
 p=\Tr_Hc,\quad v=N_Hc,\quad
 p'=2q+p,\quad v'=N_Hd=q^2+pq+v.}
\end{equation*}
Thus \(v_F(d)=Q_*\), \(v_F(v')=2Q_*\), and
\begin{equation}\label{calc:101b}
\fitmath{.86\linewidth}{v_F(p'/q)\ge j/2,\qquad
 v_F(p^2/v)\ge j,\qquad v_F(4)\ge j .}
\end{equation}
Set \(P(X)=N_D(X-\beta)\), \(R(X)=P(X)-XP'(X)\), and
\(\mathcal Q(X)=X^2+p'X+v'\).
The field \(K=F[\rho]\), its identification with the underlying
quartic vector space, and the weight \(\gamma\) are exactly those of
\eqref{calc:78b}. We will recover the critical matrix \eqref{calc:100i} with
\(\mathcal Q\) in place of \(Q\). The transfer of the joint
form alone omits the separate scalar input.
Here
\begin{equation*}
\fitmath{.86\linewidth}{q_M(d)(x)=\Tr_D(\beta N_{E/D}x)
                +\Tr_H(d e_{2,E/H}(x)).}
\end{equation*}
The proof below retains the extra scalar input and its entire contribution.

\proofstep{2}{Joint presentation with independent input offsets}\hypertarget{proofstep:3513579}{} 

The fourth powers multiplying \eqref{calc:25} satisfy
\(G_H(d,u_H+u_q)^4=\lambda_{H/F}^4=\mu_H(d)^4=1\)
by the affine-offset identity \eqref{calc:86b}. Thus the comparison uses
the single joint \(E\)-row, with the three independent input offsets
\(u_D,u_H,u_q\), and the correcting arguments
\(x_D=\mathcal Q(\beta),\qquad x_H=P(-d).\)
This simplification precedes the construction of the quadratic form.
For the source take any actual split presentation
\begin{equation*}
\fitmath{.987\linewidth}{f(X)=g_D\prod_i(X+t_i)^{m_i},\qquad m_i=\pm1,\qquad
 \mathcal Q(\beta)/f(\beta)\in U_D^{\lceil4u\rceil}.}
\end{equation*}
We use independent scalar occurrences as in \eqref{calc:34}, including when a shift
coincides with \(q\). Such shifts need not use the original scalar
label. The factorization used in \eqref{calc:33} can always be chosen with
signed lower count \(M_L=0\). More generally valuations give
\(M_L\equiv0\bmod4\), because \(B\) is an odd quarter
and \(v_F(\mathcal Q(\beta))=2Q_*\) is integral.

For the test use the exact linearization
\(P(-d)=h'_0+h'_1 d,\qquad h'_0,h'_1\in F.\)
Define \(\lambda_0=h'_1/h'_0\) and \(\sigma_0=1+q\lambda_0\).
As proved below, \(v_F(q\lambda_0)>0\) when \(h'_1\ne0\).
In that case put
\begin{equation}\label{calc:101d}
\fitmath{.86\linewidth}{a'=1/\lambda_0,\qquad b=q+a',
 \qquad P(-d)=h'_1(c+b),\qquad h'_1 b=h'_0\sigma_0 .}
\end{equation}
This is a genuine upper endpoint at the original input \(c\), with
\(v_F(b)<Q_*<C\). If \(h'_1=0\), use the ground factor \(h'_0\), omit the
test endpoint and its two ground rows, and set \(\sigma_0=1\).

The diagonal multiplier at the separate scalar input \(q\) is
\(q\Tr_E(1/(\beta+d))\). It equals \(8-\Tr_E((\beta+c)/(\beta+d))\) and thus has
strictly positive valuation. On \(D,H\) the joint
multipliers have positive valuation because both coefficients have
strictly smaller depth than \(q\). The source lower count is even and
the usual upper ground counts cancel. These facts give positive
diagonal valuations as in \eqref{calc:42}. The distinct depths within each row
give strict weighted mixed gains. Thus the actual reduced presentation
has the same label-independence and self-dual-lattice construction
as \eqref{calc:42}, using \eqref{calc:86b} and the scalar endpoint laws, with the
finite-endpoint scaling provision where needed. Explicitly,
one can first multiply all inputs and probes by the same
ground square of sufficiently negative valuation. This
puts even the possibly much deeper \(b\) in the common
window. In this argument the test ground factor is computed
for \(P(-d)\), which scales by the fourth power, since
\eqref{calc:86b} was used before introducing the rows.
The row forms and \(C,C_0\) change by a square up to
isometry, and the ground multipliers change only by squares.
The original discrepancy is unchanged by \eqref{calc:43}.
Thus the index computed with this reduced presentation is
valid already at the original coefficients.

Let \(Z=\sum_i m_i z_i,\ Y=\beta Z\), and retain the signed source
terms and four-ground blocks of \eqref{calc:100c}--\eqref{calc:100e}. The original scalar input contributes exactly
\(-q e_{2,E/F}(x)\), since its only incidence is the joint row.
Indeed each occurrence of the same ground coefficient as a probe
has its own independent variable and projected trace. We use the identity
\begin{equation*}
\fitmath{.987\linewidth}{e_{2,E/F}(x)=\Tr_H(e_{2,E/H}x)
                      +N_H(\Tr_{E/H}x).}
\end{equation*}
Let \(r=\Tr_{E/H}\), \(i=r^*\) be inclusion, and
\(\tau\) the involution of \(E/D\), also denoting its restriction to
\(H\). The polars of the two joint polynomials are
\begin{equation*}
\fitmath{.86\linewidth}{M=\beta\tau+d(ir-1),\qquad
 M'=M+q i\tau r .}
\end{equation*}
After the test ground plane is split off as in \eqref{calc:99m}, the
entire joint and test part, including its source-column coupling, is
\begin{equation}\label{calc:101f}
\fitmath{.86\linewidth}{-\tfrac12\Tr_E(xM'x)
      +\Tr_E(x(Y+cz_H))
      +bN_H z_H-\Tr_H(cz_H^2).}
\end{equation}
The \(c\) in the test endpoint terms is the original test input.
Terms involving \(z_H\) are absent when \(h'_1=0\).

\proofstep{3}{The normalized resolvent congruence}\hypertarget{proofstep:3517122}{} 

Put \(\mathcal K=r M^{-1}i\). We use \eqref{calc:99n}--\eqref{calc:99q} with \(d,p',v'\) in
place of \(c,p,v\). Their proof uses only positive depth separation,
the trace bound \eqref{calc:101b}, and the quadratic étale algebra
\(F[\xi]/(\xi^2-v')\). The algebra may be split. In this notation
\begin{equation*}
\fitmath{.987\linewidth}{\mathcal K=k_0\tau+k_1\bar d,\qquad
 -P'(\xi)/R(\xi)=k_0+k_1\xi .}
\end{equation*}
The following slightly sharper congruence will be useful:
\begin{equation}\label{calc:101g}
\fitmath{.86\linewidth}{v_F(q k_0)>0,\quad v_F(q^2 k_1/2)>0,\quad
 v_F(q\lambda_0)>0,\quad
 v_F\!\left(q(k_0+p'k_1/2-\lambda_0)\right)>j .}
\end{equation}
Zero terms have infinite order. To verify the strict last bound
directly, set
\begin{equation*}
\fitmath{.987\linewidth}{x=E_2/v',\quad z=\xi E_3/(v')^2,\quad y=\xi^3 E_1/(v')^2,\quad
 t=p'/\xi,\quad D=n/(v')^2-x-3,\quad L=z+3y,\quad J=x+2,}
\end{equation*}
where \(P=X^4-E_1X^3+E_2X^2-E_3X+n\). Then \(x,z,y,L,J\) have
strictly positive order, \(t\) has order at least \(j/2\), and \(D\)
is a unit. Direct expansion gives
\begin{equation*}
\fitmath{.987\linewidth}{\begin{aligned}
 \xi k_0&=(LD+4yJ)/(D^2-4y^2),\\
 v' k_1/2&=-(JD+Ly)/(D^2-4y^2),\\
 \xi\lambda_0&=
    \bigl(L+tJ+(t^2-4)(y+t)\bigr)/(D-ty+4-t^2).
\end{aligned}}
\end{equation*}
The denominator on the last line is \(h'_0/(v')^2\), a unit.
Modulo terms of order \emph{strictly greater} than \(j\), the expression
\(\xi(k_0+p'k_1/2)\) is
\(L/D-tJ/D-tLy/D^2 ,\)
whereas \(\xi\lambda_0\) is \(L/D+tJ/D+tLy/D^2\).
Indeed every discarded term containing \(4\) or \(t^2\) has at least
one additional factor of positive order. The differences containing
\(2t\) do too. Since \(v_F(2t)\ge j\) and \(q/\xi\) is a unit, this
proves \eqref{calc:101g}.

\proofstep{4}{Class of the extra scalar rank-two term}\hypertarget{proofstep:3518942}{} 

Write \(N_H(z)=z\bar z\), with polar \(\tau\) for the raw trace
pairing. Completing in either order the bordered polar
\begin{equation*}
\fitmath{.987\linewidth}{\begin{pmatrix}-M&i\\ r&q^{-1}\tau\end{pmatrix}}
\end{equation*}
gives the exact class identity
\begin{equation}\label{calc:101h}
\fitmath{.86\linewidth}{[-q_{M'}]=[-q_M(d)]+[Q_{\rm aux}]-[q^{-1}N_H],\quad
 Q_{\rm aux}(z)=(q^{-1}+k_0)N_Hz+
                         \tfrac{k_1}2\Tr_H(\bar d z^2).}
\end{equation}
Let \(a_0=1+q k_0\) and \(\mathcal D=a_0^2-q^2 v' k_1^2\).
This is the determinant ratio of \(Q_{\rm aux}\) to \(q^{-1}N_H\).
It is a square, since \(a_0\) is a unit and the second term has
order strictly greater than \(2e\) by \eqref{calc:101g}. Its value at \(1\) satisfies
\begin{equation*}
\fitmath{.987\linewidth}{q Q_{\rm aux}(1)
       =1+q(k_0+p'k_1/2)\equiv \sigma_0\pmod{\pp_F^{j+1}} .}
\end{equation*}
Both sides are units. The ratio belongs to the norm group of \(H/F\).
The determinant and this represented value determine the binary, so
\begin{equation}\label{calc:101i}
\fitmath{.86\linewidth}{Q_{\rm aux}\simeq q^{-1}\sigma_0 N_H,\qquad
 [-q_{M'}]=[-q_M(d)]+\lambda(\sigma_0)T_H .}
\end{equation}
Here \(\lambda(x)=\langle x\rangle-\langle1\rangle\).
Indeed \(N_H\) and \(T_H=V_H(1)\) have the same signed discriminant,
and multiplying their difference or the change of scale by the
additional factor in \(I(F)\) gives zero in \(I^3(F)\).

\proofstep{5}{The original test endpoint binary}\hypertarget{proofstep:3520458}{} 

The full inverse exists by \eqref{calc:101h}. The rank-two inverse identity yields
\begin{equation}\label{calc:101j}
\fitmath{.86\linewidth}{\begin{aligned}
 \mathcal K'&=r(M')^{-1}i
       =\mathcal K(1+q\tau\mathcal K)^{-1}
        =k'_0\tau+k'_1\bar d,\\
 k'_0&=\frac{k_0 a_0-qv' k_1^2}{\mathcal D},\qquad
 k'_1=\frac{k_1}{\mathcal D}.
\end{aligned}}
\end{equation}
When \(h'_1\ne0\), completion in \(x\) in \eqref{calc:101f} therefore leaves the
following test binary:
\begin{equation}\label{calc:101k}
\fitmath{.86\linewidth}{Q_{\rm eff}(z_H)=b' N_H z_H-
               \Tr_H(c_*z_H^2),\qquad
 b'=b+v k'_0,\quad c_*=c-\tfrac{k'_1}{2}c^2\bar d .}
\end{equation}
One has \(v_F(b')=v_F(b)<Q_*\) and \(v_F(c_*)=C\) by \eqref{calc:101g} and
\eqref{calc:101j}. Its determinant ratio to \(bN_H\) is
\((b'/b)^2(1-4N_H(c_*)/(b')^2)\), a square by strict depth.

For the scale, write
\(r_0=p+q(p^2/v-2)=p'+q(p^2/v-4).\)
The identity \(\Tr_H(c^2\bar d)=v r_0\) gives
\begin{equation}\label{calc:101l}
\fitmath{.86\linewidth}{Q_{\rm eff}(1)/b-N_H(1-c/b)
     =\frac vb\left(k'_0+\tfrac{r_0 k'_1}{2}-\frac1b\right).}
\end{equation}
To evaluate the right side, put \(x_0=q k_0,\ y_0=q p' k_1/2\).
Then \(x_0\) has positive order and \(v_F(y_0)>j/2\).
By \eqref{calc:101g}, \(q\lambda_0\equiv x_0+y_0\) modulo terms of order
strictly greater than \(j\). Since \(q/b=q\lambda_0/(1+q\lambda_0)\),
the geometric expansion gives
\begin{equation*}
\fitmath{.987\linewidth}{q/b\equiv x_0/a_0+y_0/a_0^2
                  \pmod{\pp_F^{j+1}} .}
\end{equation*}
On the other hand \eqref{calc:101j} gives the same expansion for
\(q(k'_0+r_0 k'_1/2)\). Indeed the term \(q^2v' k_1^2\) has order
strictly greater than \(2e\), and
\(q(r_0-p')k_1/2\) has order greater than \(j\) by \eqref{calc:101b}, \eqref{calc:101g}.
Finally \(v_F(v/(bq))=2C-v_F(b)-Q_*>0\). Thus \eqref{calc:101l} has order
strictly greater than \(j\). Its two unit terms differ by a norm
factor. The same binary classification proves
\begin{equation}\label{calc:101m}
\fitmath{.86\linewidth}{Q_{\rm eff}\simeq bN_H .}
\end{equation}
The proof accounts for the entire shifted test coefficient even
though \(c\) and \(d\) have distinct valuations.

\proofstep{6}{Removable lifts of the source cross terms}\hypertarget{proofstep:3522741}{} 

It remains to check the complete effect of \(Y\) in \eqref{calc:101f}. Keep
\(g_Y=rM^{-1}Y\) and let
\(L_{\rm aux}=q^{-1}\tau+\mathcal K .\)
Completing in the full joint variable, and then the test binary,
leaves the source contribution
\begin{equation}\label{calc:101n}
\fitmath{.86\linewidth}{\begin{aligned}
 &\tfrac12\Tr_E(YM^{-1}Y)
  -\tfrac12\Tr_H(g_Y L_{\rm aux}^{-1}g_Y)
  -\tfrac12\Tr_H(h_Y B_{\rm eff}^{-1}h_Y),\\
 &\hspace{12mm}
 h_Y=c\,r(M')^{-1}Y=c(1+q\mathcal K\tau)^{-1}g_Y,\qquad
 B_{\rm eff}=b'\tau-2c_* .
\end{aligned}}
\end{equation}
The last term is absent when \(h'_1=0\). Eliminating the negative
joint block adds the square with inverse \((M')^{-1}\). Eliminating
the positive test block then subtracts the square at \(h_Y\).
The two terms of the first completion are separated by
\begin{equation*}
\fitmath{.987\linewidth}{(M')^{-1}
    =M^{-1}-M^{-1}i(q^{-1}\tau+\mathcal K)^{-1}rM^{-1}.}
\end{equation*}
The first term of \eqref{calc:101n} is retained exactly in the critical-field
matrix \eqref{calc:100h} with \(d,p',v'\) in place of \(c,p,v\). The following
estimates concern the last two terms.

We use the integral free rank-two ground algebra
\(\OO_F[d/q]\) with basis \(1,d/q\). It has monic equation
\(X^2-(p'/q)X+v'/q^2=0\)
with integral coefficients and unit constant term. In particular its
multiplication, trace, norm, and involution all have integral
coordinate formulas. The same holds for multiplication by
\((d/q)^{-1}\). No unimodularity of the trace pairing on this order is
being assumed. The estimates use its two ground coordinate maps and
their raw adjoints individually.

In \eqref{calc:100g} use \(A=-Jm_\beta\), \(J=\Tr_D/3-1\), and
\(X=-(1-A^2/v')^{-1}AZ\). Since \(B>Q_*\), its two raw orientations
have order at least \(B\) as maps of \(Z\). Consequently
\begin{equation*}
\fitmath{.987\linewidth}{g_Y=d^{-1}\Tr_D X+
                       (v')^{-1}\Tr_D AX}
\end{equation*}
has ground coefficient maps of order at least \(B-Q_*+3u/4\)
on \(Z\), with adjoints of order at least \(B-Q_*\). The extra
forward gain is the quartic trace ideal. Here a sum of several such
maps is still a map of all the signed source variables, since
\(Z=\sum m_i z_i\).

The auxiliary inverse has the explicit quadratic expression
\begin{equation*}
\fitmath{.987\linewidth}{\tfrac12\Tr_H(t L_{\rm aux}^{-1}t)
   =\frac{(q^{-1}+k_0)N_H(t)
                -(k_1/2)\Tr_H(d t^2)}
               {(q^{-1}+k_0)^2-v' k_1^2}.}
\end{equation*}
The denominator has order \(-2Q_*\). In the integral ground basis,
all numerator coefficients have order at least \(-Q_*\) by \eqref{calc:101g}.
Substituting \(t=g_Y\) gives a lift in both orientations of order at
least
\(Q_*+2(B-Q_*)+3u/4=B+\alpha+3u/4 .\)
For the remaining test cross term,
\((1+q\mathcal K\tau)^{-1}=(a_0-q k_1\bar d\,\tau)/\mathcal D\)
has integral coordinates in the same basis. The multiplier \(c\)
equals \(q(d/q-1)\), so the two ground maps of \(h_Y\) have orders
at least \(B+3u/4\), and their adjoints at least \(B\).
The inverse gives
\begin{equation*}
\fitmath{.987\linewidth}{\tfrac12\Tr_H(t B_{\rm eff}^{-1}t)
     =\frac{b'N_H(t)+\Tr_H(\bar c_*t^2)}
                  {(b')^2-4N_H(c_*)}.}
\end{equation*}
The coordinates of \(c_*\) have order at least \(Q_*\) by \eqref{calc:101g},
\eqref{calc:101j}--\eqref{calc:101k}. Thus the coefficients of this quadratic in ground
coordinates have orders at least \(-v_F(b)\). Substitution of \(h_Y\)
gives lift order at least \(2B-v_F(b)+3u/4>B+3u/4\).

All of these are estimates on the actual one-sided polynomial lifts.
In each product use one forward coefficient map and one adjoint. Both
orientations have the stated bound because each forward coordinate
has the trace gain. In particular there is no loss from the test
different or from division by two.

The two extra terms in \eqref{calc:101n} therefore have strictly higher order
than \(B+3u/4\). The other discarded trace squares are those in
\eqref{calc:100c}--\eqref{calc:100d}. The weighted Newton proof of \eqref{calc:100i}--\eqref{calc:100m} applies
unchanged, with \(B>Q_*\) and signed lower count even. The exact
inverse has a unit rank-one denominator. The base lift loses at most
\(u/4\), while the new terms and the trace squares all have normalized
order at least \(3u/4\). Hence the comparison removes these terms by
an actual isometry.

\proofstep{7}{Residual Witt class for scalar-leading tests}\hypertarget{proofstep:3527128}{} 

The test endpoint and its two ground rows in \eqref{calc:101m} restore the
reference class \(-V_H(b)\). Together with the test constants
this gives \(-\lambda(h'_0\sigma_0)T_H\) by \eqref{calc:101d}.
If \(h'_1=0\), the same formula holds directly with \(\sigma_0=1\).
The additional term \(+\lambda(\sigma_0)T_H\) in \eqref{calc:101i} cancels this
extra factor in \(W(F)\), since \(I^3(F)=0\). The fourth powers were
already removed by \eqref{calc:86b}. The increase of virtual rank by eight contributes no sign, since \(8\langle a\rangle=0\) in \(I^3(F)\) for any line \(\langle a\rangle\), and \(4V_H(1)=0\) in the Witt
group. Thus there is no additional scalar normalization.

Put \(G=g_D\prod_{\rm upper} t_i^{m_i}\). With the conventions of
\eqref{calc:100m}, including the same literal transfer weight, the result is
\begin{equation}\label{calc:101o}
\fitmath{.86\linewidth}{{\begin{aligned}
 [U_{\rm red}]={}&[-q_M(d)]+\Tr_{K/F}
               \bigl(\langle\gamma/2\rangle\mathcal D_K\bigr)
        -V_E+M_L T_D-\lambda(G)T_D-\lambda(h'_0)T_H,\\
 \mathcal D_K={}&
 \left\langle\diag\bigl(m_i(\rho+t_i)\bigr)
       +\frac{\rho\,\mathcal Q(\rho)}{v'-\rho^2}mm^{\mathsf T}\right\rangle
           -\mathop{\perp}_{\rm upper}\langle m_i t_i\rangle .
 \end{aligned}}}
\end{equation}
For \(M_L=0\) the terms \(M_LT_D\) and \(\lambda(G)T_D\) vanish,
the second because \(v_F(G)=2Q_*\) is even and \(d_D\) is unramified.
In particular \eqref{calc:101o} has precisely the shape of the test-leading
critical-field expression with coefficient \(d=q+c\). Its norm has
even valuation and the root separation is between an odd quarter
and an integer, so any subsequent argument using an odd valuation
of the test norm needs to be checked separately.

\proofstep{8}{Fixed-norm variation for scalar-leading tests}\hypertarget{proofstep:3528948}{} 

Let \(D/F\) be a primitive quartic, \(H/F\) a ramified quadratic of break \(j\), \(E=DH\), and \(q\in F^\times\), \(\beta\in D^\times\), \(c\in H^\times\) the scalar-leading coefficients.
Write
\(B=v_F\beta,\qquad C=v_Fc,\qquad Q_*=v_Fq<\min(B,C).\)
The source and test coefficients have odd intrinsic valuations.
Put
\begin{equation*}
\fitmath{.987\linewidth}{p=\Tr_H c,\quad v=N_Hc,\quad d=q+c,\quad
p'=p+2q,\qquad v'=q^2+pq+v .}
\end{equation*}
Thus $v_F(d)=Q_*$ and $v_F(v')=2Q_*$.

Let
\begin{equation*}
\fitmath{.987\linewidth}{P(X)=N_D(X-\beta)=X^4-E_1X^3+E_2X^2-E_3X+n,\qquad
R(X)=P(X)-XP'(X).}
\end{equation*}
Write \(P(-d)=h'_0+h'_1d\) exactly in \(H\).
For the joint form put
\begin{equation*}
\fitmath{.987\linewidth}{q_M(d)=\Tr_{D/F}(\beta N_{E/D})
       +\Tr_{H/F}(d e_{2,E/H}).}
\end{equation*}
It is the joint term after separating the scalar-input rank correction. That rank correction is accounted for separately in the full-row argument.

The exact variation identity is
\begin{equation}\label{calc:101p}
\fitmath{.86\linewidth}{{\displaystyle
\gamma_F(q_M(d))=
  \gamma_F(q_{\rm sp}(v'))\,\kappa_{H/F}(d_D h'_0),}}
\end{equation}
where \(d_D\) is the source discriminant square class and
\begin{equation*}
\fitmath{.987\linewidth}{q_{\rm sp}(v')(x_1,x_2)=
 \Tr_{D/F}(\beta x_1x_2)
   +e_{2,D/F}(x_1)+v'e_{2,D/F}(x_2).}
\end{equation*}
Both forms have Witt class in \(I^2(F)\).
No extra sign depending on the residue degree occurs in \eqref{calc:101p}.

Apply \eqref{calc:99c}--\eqref{calc:99e}
with $d,p',v'$ in place of $c,p,v$. Here $v_Fp'\ge Q_*$
and $B>Q_*$. The auxiliary algebra $J$ may be split, unramified
or ramified. For any distinct split pair $d_1d_2=v'$ the reference
is
\begin{equation}\label{calc:101r}
\fitmath{.987\linewidth}{q_{{\rm sp},d_1,d_2}
 =\Tr_D(\beta x_1x_2)+d_1 e_{2,D}(x_1)+d_2 e_{2,D}(x_2)
 \ \sim_W\ q_{\rm sp}(v').}
\end{equation}
The equivalence follows by the scaling after
\eqref{calc:99g}, even if $v'=1$. The ground
square-class calculation therefore gives
\[
 \gamma_F(q_M(d))/\gamma_F(q_{\rm sp}(v'))=\kappa_H(d_D S_{p'}),
 \qquad S_{p'}=n-E_2 v'-3(v')^2-E_1 v'p'.
\]
Translation fixes the discriminant $(p')^2-4v'=p^2-4v$ of
valuation $2C+j$, whereas $v_FS_{p'}=4Q_*$. Hence
\begin{equation}\label{calc:101w}
\fitmath{.86\linewidth}{v_F(h'_0/S_{p'}-1)
 = 2Q_*+2C+j-4Q_*=j+2(C-Q_*)>j .}
\end{equation}
Thus $\kappa_H(h'_0/S_{p'})=1$ also at $j=2e$, proving
\eqref{calc:101p}.

In particular the class
\([q_M(d)]-[q_{\rm sp}(v')]-T_DT_H-\lambda(h'_0)T_H\)
is zero over \(F\). This is the exact ground normalization to be used after the scalar-input and upper-test Schur corrections have been included.

\proofstep{9}{Scalar-leading interpolation at the repeated endpoint}\hypertarget{proofstep:3531774}{} 

Let \(q\in F^\times\) dominate both field coefficients, with
\(B=v_F(\beta)\), \(C=v_F(c)\), and \(Q_*=v_F(q)<\min(B,C)\).
Put
\begin{equation*}
\fitmath{.987\linewidth}{d=q+c,\qquad p'=\Tr_{H/F}d,\qquad
 v'=N_{H/F}d,\qquad \mathcal Q(X)=X^2+p'X+v'.}
\end{equation*}
Then \(v_F(v')=2Q_*\), \(v_F(p')>Q_*\) when \(p'\ne0\), and
\(Q_0(Y)=\mathcal Q(qY)/v'\equiv(1+Y)^2\pmod{\pp_F}.\)
We use \(P,R,\rho,K\) from \eqref{calc:78a}, so
\begin{equation*}
\fitmath{.987\linewidth}{P(X)=N_D(X-\beta),\qquad
 R(X)=P(X)-XP'(X)=n-E_2X^2+2E_1X^3-3X^4,\qquad
 R(\rho)=0,\qquad v_F(\rho)=B.}
\end{equation*}
This section proves the source interpolation and the complete Hilbert-symbol comparison for its critical-field matrix. The ordinary scalar input and every ground block in the scalar-leading form must be included in the preceding reduction to that matrix.

\proofstep{10}{Interpolation with two copies at \(q\)}\hypertarget{proofstep:3532723}{} 

Work over a ground field with at least twelve distinct nonzero residue elements different from \(1\). As in the odd-test interpolation, this condition may be arranged by an odd unramified extension in the full descent argument. Choose lifts \(s_1,\ldots,s_{12}\) of such distinct residue elements. Form the monic polynomial
\begin{equation*}
\fitmath{.987\linewidth}{M(Y)=\frac{P(qY)}{q^4}
                 \left(\frac{R(qY)}{-3q^4}\right)^2 .}
\end{equation*}
Its degree is twelve, its coefficients are integral, and its reduction is \(Y^{12}\), because every conjugate of \(\beta/q\) has strictly positive valuation, as do the roots of \(R(qY)\). Seek twelve units \(u_i\equiv s_i\pmod{\pp_F}\) satisfying
\begin{equation}\label{calc:101x}
\fitmath{.86\linewidth}{\frac{(1+Y)^2\prod_i(1+u_iY)-Q_0(Y)\prod_i(1+s_iY)}{Y}
                  \equiv0\pmod {M(Y)}.}
\end{equation}
The numerator vanishes at \(Y=0\) identically, so its quotient is a polynomial with integral coefficients. The equations take values in the free rank-twelve algebra \(\OO_F[Y]/M\). At the initial residue solution \(u_i=s_i\), the Jacobian columns reduce to
\begin{equation*}
\fitmath{.987\linewidth}{(1+Y)^2\prod_{k\ne i}(1+\bar s_kY)
                          \quad\bmod Y^{12}.}
\end{equation*}
The twelve products of degree at most eleven form a basis by evaluation at the twelve distinct points \(-1/\bar s_i\). Multiplying by \((1+Y)^2\) is an automorphism modulo \(Y^{12}\). The Jacobian is therefore invertible, and multivariable Hensel proves \eqref{calc:101x}.

Set
\begin{equation}\label{calc:101y}
\fitmath{.86\linewidth}{{\qquad
 f(X)=v'(1+X/q)^2\prod_i\frac{1+u_iX/q}{1+s_iX/q}.
 \qquad}}
\end{equation}
The denominators are units at \(\beta\) and \(\rho\), and \eqref{calc:101x} implies
\begin{equation*}
\fitmath{.987\linewidth}{f(\beta)=\mathcal Q(\beta),\qquad
              f(\rho)=\mathcal Q(\rho),\qquad f'(\rho)=\mathcal Q'(\rho).}
\end{equation*}
The factor \(R^2\) supplies the derivative identity. Equal opposite pairs with \(u_i=s_i\) can be cancelled before forming the endpoint presentation. Relabel the retained pairs by \(1\le i\le r\), allowing \(r=0\). The source list has two independent numerator copies at \(q\), the numerator shifts \(q/u_i\) and denominator shifts \(q/s_i\). All are upper, and the ground product obtained on pulling out the shifts is exactly \(v'\). The restriction \(\bar s_i\ne1\) separates all the simple pairs from the two copies at \(q\).

\proofstep{11}{Critical-field symbol and its diagonal factor}\hypertarget{proofstep:3535287}{} 

For the upper critical-field matrix of \eqref{calc:100i}, with the displayed \(\mathcal Q\) and \(v'\) and the full upper references subtracted as in \eqref{calc:100m}, put
\begin{equation*}
\fitmath{.987\linewidth}{x=v'/\rho,\qquad t=v'/q,\qquad
 G(X)=\frac{X^4R(v'/X)}{-3(v')^4},\qquad
 \Psi(X)=Xf(v'/X)/v'.}
\end{equation*}
Then \(v_F(x)=2Q_*-B<Q_*=v_F(t)\), \(G(0)=1\), \(G(x)=0\), and
\begin{equation*}
\fitmath{.987\linewidth}{\Psi(x)=x+p'+v'/x,\qquad
 \Psi'(x)=1-v'/x^2=:W .}
\end{equation*}
In particular \(W\ne0\). Define
\begin{equation*}
\fitmath{.987\linewidth}{U=\Psi(x)/x,\qquad
 w_i=1+a_i/x,\qquad
 S=\sum_i m_i\lambda_K(w_i),}
\end{equation*}
where the signed parameters of \(\Psi(X)/X\) are two copies \(a_i=t\) of multiplicity \(+1\), the simple numerators \(tu_i\) of multiplicity \(+1\), and the simple denominators \(ts_i\) of multiplicity \(-1\). They satisfy \(\prod_iw_i^{m_i}=U\). In the notation of the critical-field comparison the precise classes to compare are
\begin{equation}\label{calc:101z}
\fitmath{.86\linewidth}{\mathcal D_K=\langle-\rho\rangle\bigl(S-\lambda_K(U/W)\bigr),
 \qquad \mathcal T_K=\langle v'\rangle\lambda_K(W).}
\end{equation}
The signed sum of the upper exponents need not vanish for this reduction. Each actual upper diagonal has had its reference line subtracted individually, and contributes
\begin{equation*}
\fitmath{.987\linewidth}{m_i\langle t_i\rangle\lambda_K(1+\rho/t_i)
           =m_i\langle-\rho\rangle\lambda_K(1+\rho/t_i)}
\end{equation*}
by the same Steinberg identity as in \eqref{calc:100aa}. The two rank-one completion lines are \(\langle b\rangle-\langle\rho\rangle\), where \(b=\rho \mathcal Q(\rho)/(v'-\rho^2)\). This follows from both interpolation identities in \eqref{calc:101y}. Thus the derivation of \eqref{calc:101z} also includes the two repeated shifts.

As in \eqref{calc:100ac}, the difference in \eqref{calc:101z} belongs to \(I^2(K)\). Its Clifford sign is the product of \((\Psi(x),\Psi'(x))_K\) and the pair symbols from the signed list. For every simple factor, the contribution is exactly the one in \eqref{calc:100ac}. Pair terms involving a simple factor and one of the two copies at \(t\) occur twice and have product one. Equivalently the associated evaluation at the simple endpoint includes the square of the extra factor. The two identical numerator lines themselves contribute once:
\begin{equation}\label{calc:101aa}
\fitmath{.86\linewidth}{(1+t/x,1+t/x)_K=(1+t/x,-1)_K=(G(-t),-1)_F .}
\end{equation}
This contribution is required even though the normalized rational function has only one geometric root at \(-t\).

\proofstep{12}{Critical contributions away from the double zero}\hypertarget{proofstep:3537986}{} 

We use the rational-function reciprocity of \eqref{calc:100ad}, applied to the three-fold Pfister form with entries \(G,\Psi,\Psi'\). At \(G=0\), the residue sign is \((\Psi(x),\Psi'(x))_K\). At the simple zeros and poles it is the product in \eqref{calc:100ac} over the simple factors. At \(X=0\), \(G\) has residue one, so the sign is trivial even though \(\Psi\) now has a simple pole. At infinity \(\Psi'=1+O(X^{-2})\), so the residue sign is again trivial. The remaining finite points are the critical points of \(\Psi\), including its double zero.

Normalize \(X=tY\). Put
\begin{equation*}
\fitmath{.987\linewidth}{N(Y)=\prod_{i=1}^r(Y+u_i),\qquad D(Y)=\prod_{i=1}^r(Y+s_i),}
\end{equation*}

\begin{equation*}
\fitmath{.987\linewidth}{\phi(Y)=\frac{\Psi(tY)}t
        =\frac{(Y+1)^2N(Y)}{Y D(Y)}
        =(Y+1)^2g(Y),\qquad g(Y)=\frac{N(Y)}{Y D(Y)}.}
\end{equation*}
Set \(A(Y)=(Y+1)^2N(Y)\) and \(B_0(Y)=YD(Y)\). The monic Wronskian
\(\mathcal W=A'B_0-AB_0'\) has degree \(2r+2\) and reduction
\begin{equation*}
\fitmath{.987\linewidth}{\overline{\mathcal W}
                 =(Y+1)^2\prod_i(Y+\bar s_i)^2 .}
\end{equation*}
The residue classes \(-1,-\bar s_1,\ldots,-\bar s_r\) are
distinct, each of multiplicity two. A Hensel quadratic with
a repeated root away from \(-1\) contributes trivially by even
multiplicity. For a separable factor reducing to
\((Y+\bar s_i)^2\), work in its quadratic algebra and write \(z\)
for the image of \(Y\). Then the derivative \(B_0'(z)\) is a unit. As in \eqref{calc:100ae}, every factor has the form \(Y^2+2bY+d\) with \(b\in\OO_F\) and \(d\in\OO_F^\times\), because \(\mathcal W'\equiv0\bmod2\) and the factors are pairwise comaximal even modulo \(2\). The critical value \(\phi(z)=A'(z)/B_0'(z)\) is integral, with nonzero residue \((-\bar s_i+1)^2/(-\bar s_i)\). It is a ground element modulo \(2\), as both derivatives have only even powers modulo \(2\) and \(z^2\) is ground modulo \(2\).

The polynomial controlling the other entry is exactly
\begin{equation*}
\fitmath{.987\linewidth}{G(tY)=1-\frac{2E_1t}{3v'}Y+\frac{E_2t^2}{3(v')^2}Y^2
                         -\frac{nt^4}{3(v')^4}Y^4 .}
\end{equation*}
All its nonconstant coefficients lie in \(\pp_F\) since \(B>Q_*\), and its odd-power coefficient lies in \(2\pp_F\). Therefore in the quadratic order one has
\begin{equation*}
\fitmath{.987\linewidth}{G(tz)=g_i(1+2h_i z),\qquad
 \phi(z)=a_i'(1+2k_i z),\qquad
 g_i,a_i'\in\OO_F^\times,\quad h_i\in\pp_F,\quad
 k_i\in\OO_F .}
\end{equation*}
Here \(B_0'(z)\) is invertible already in the order, since
its reduction is coprime to \((Y+\bar s_i)^2\). This justifies
division modulo \(2\) even when \(B_0(z)\) has positive valuation.
The proof of \eqref{calc:100ag} now applies. The norm of the first parenthesis is square, the norm of the second is square or unramified, and their increments have total normalized order strictly above \(2e\). Thus the product in each such pair is one. This leaves just the pair over \(-1\).

\proofstep{13}{Cancellation of the repeated-line symbol}\hypertarget{proofstep:3540773}{} 

The function \(g(Y)=N(Y)/(Y D(Y))\) is regular and a unit near \(Y=-1\). It reduces there to \(1/Y\), so \(g'(-1)\) is also a unit. The derivative is exactly
\(\phi'(Y)=(Y+1)\{2g(Y)+(Y+1)g'(Y)\}.\)
The second factor reduces to a function with a simple zero at \(-1\), since its derivative there reduces to \(g'(-1)\). Hensel therefore gives one ground root \(w\equiv-1\bmod\pp_F\) of this second factor, with
\begin{equation}\label{calc:101ab}
\fitmath{.86\linewidth}{2g(w)+(w+1)g'(w)=0,\qquad v_F(w+1)=e .}
\end{equation}
The two points \(-1,w\) are distinct, both simple critical points, and exhaust this quadratic Hensel factor. The point \(-1\) is also a double zero of \(\phi\).

At \(X=-t\) the order of \(\Psi\) is two and its leading unit is \(g(-1)/t\). The order of \(\Psi'\) is one. Thus the Pfister residue sign at this point is
\((G(-t),t g(-1))_F .\)
At \(X=tw\) the derivative has order one, and
\(\Psi(tw)=t(w+1)^2g(w)\). The sign there is
\((G(tw),t g(w))_F .\)
These are the second residues. A double zero of the endpoint function cannot be treated as two isolated simple zeros.

The two \(G\) values have the same square class. Indeed \(G(tY)\) has nonconstant coefficients in \(\pp_F\) and derivative in \(2\pp_F[Y]\). Taylor expansion at \(-1\), with \(v_F(w+1)=e\), gives
\(G(tw)/G(-t)\in U_F^{2e+1}.\)
Here the linear Taylor term has order at least \(e+1+e\), and the higher terms have order at least \(1+2e\). Also \(G(-t)\) is a principal unit.

By reciprocity the product of the signs at \(G=0\) and the simple endpoints equals the product of these two critical residues. Including the additional line symbol \eqref{calc:101aa}, the full comparison therefore reduces to
\begin{equation*}
\fitmath{.86\linewidth}{{\qquad
 c_K(\mathcal D_K-\mathcal T_K)
             =\bigl(G(-t),-g(w)/g(-1)\bigr)_F .
 \qquad}}
\end{equation*}
Expand the regular function \(g\) at \(w\). Its Taylor coefficients there are integral, since \(wD(w)\) is a unit. By \eqref{calc:101ab},
\begin{equation*}
\fitmath{.987\linewidth}{\begin{aligned}
 g(-1)&\equiv g(w)-(w+1)g'(w)
                            &&\pmod{4\OO_F}\\
      &\equiv 3g(w)         &&\pmod{4\OO_F}.
 \end{aligned}}
\end{equation*}
Consequently
\begin{equation*}
\fitmath{.987\linewidth}{-g(w)/g(-1)\equiv-1/3\equiv1
                                         \pmod{4\OO_F}.}
\end{equation*}
This is a square or an unramified square class. Its Hilbert symbol with the unit \(G(-t)\) is one. Thus
\begin{equation}\label{calc:101ad}
\fitmath{.86\linewidth}{{\qquad
             \mathcal D_K=\mathcal T_K
                         \quad\text{in }W(K).
 \qquad}}
\end{equation}
The conclusion follows from the vanishing Clifford invariant in \(I^2(K)\), so it is valid before applying the original weighted trace transfer. The argument uses every simple numerator and denominator factor and the self-symbol of the two equal top endpoints. It also covers \(r=0\) when the sole critical pair is the double zero and its companion.

The normalized transfer of the right side in \eqref{calc:101ad} is the split joint form minus its split diagonal, exactly as in the test-leading case of \eqref{calc:100ab}, with \(v'\) in place of \(v\). This statement concerns the critical-field matrix after the scalar-leading Schur reduction. The remaining scalar and test constants belong to that reduction and must be combined with \eqref{calc:101ad} in the full comparison.

\proofstep{14}{Cancellation of the constants and descent}\hypertarget{proofstep:3544341}{} 

Apply \eqref{calc:101ad} to \eqref{calc:101o} with the actual weight of \eqref{calc:100f}. The signed lower count is zero and \(G_{\rm src}=v'\). Since \(v_F(v')=2Q_*\) is even and \(d_D\) is unramified, \(\lambda(v')T_D=0\). The split diagonal \(\langle1,v'\rangle[e_{2,D/F}]\) is in \(I^2(F)\) with Clifford symbol
\((-v',-3d_D)_F=1\)
because \(-3d_D\) is also unramified or square. Thus the transferred source contribution is precisely \([q_{\rm sp}(v')]\). Since \(V_E=T_DT_H\), \eqref{calc:101p} gives
\begin{equation*}
\fitmath{.86\linewidth}{[U_{\rm red}]=-[q_M(d)]+[q_{\rm sp}(v')]-T_DT_H-\lambda(h'_0)T_H=0.}
\end{equation*}
The last two terms have order dividing two. In particular the intrinsic index is one. The original class of \eqref{calc:45} is in \(I^2\) by \eqref{calc:47}, so it too vanishes.

If the original residue field has too few distinct parameters for \eqref{calc:101x}, use the unramified extension of degree five as in \eqref{calc:100a}. The original normalized presentation of \eqref{calc:45} extends by scalars, including the four \(H\)-rows of \eqref{calc:33}, the separate \(q\)-input and every fixed offset by the unramified trace argument. The base-changed defining field stays primitive; all relative depths and conductors are unchanged. Compute the intrinsic sign there by the new presentation. The original extended class therefore vanishes there by \eqref{calc:47}, and odd-degree Witt retraction gives its vanishing over \(F\). This proves \eqref{calc:101a}, including the relative Hasse sign in \eqref{calc:50} over the given field.

Finally \(s>320(e+1)\) implies both \(s>6w_D\) and \(s>24e\). The scalar and inverse theorems apply, and the smaller-depth, primitive, unramified and separated tests were disposed of before \eqref{calc:22}. A scalar twist with height below the quartic depth may, when needed, be moved to the quartic as in the reduction to \eqref{calc:25}. The remaining odd core is covered by \eqref{calc:100a}, and the remaining higher scalar by the present proof. This proves the asserted factor comparison throughout the family.
\end{proof}

\subsection{Tate integrals for tests induced from ramified fields}

\begin{proposition}[Ramified induction tests on exact Tate supports]\label{calcs:D1.50}
For \(D/F\) without a quadratic intermediate field and odd \(s>6w\), every ramified quadratic core of Swan conductor \(B_0\ge4j+1\), where \(j\) is its inducing-field break, and every scalar translate has the signed comparison. All rank-one and rank-two tests therefore agree when also \(s\ge24e-3\); the inverse on field labels at each fixed embedded coefficient
holds throughout \(s>6w\).
\end{proposition}
\begin{proof}
\proofstep{1}{Comparison for ramified cores with \(B_0\ge4j+1\)}\hypertarget{proofstep:3546961}{}  Put \(w=\delta_{D/F}-3\).
We transport the field characters and their normalized Tate sums,
including the quadratic correspondence, to the range of
\eqref{calc:100a}--\eqref{calc:101a}. Only the comparison there
needs the larger threshold. No logarithmic approximation is needed
at the lower levels.

Let \(D/F\) be the primitive quartic of odd source Swan \(s\), and
\(H/F\) the genuine inducing field for an odd quadratic test of Swan
\(B_0\) and break \(j\). We use the two configurations of \eqref{calc:25}. In the
second there is a dominating scalar of height \(h>\max(s/4,B_0/2)\).
Write
\begin{equation*}
\fitmath{.987\linewidth}{E=DH,\qquad W=2w+j_D=\max(2w+j,w+4j),\qquad
 t=\max(s/4,B_0/2,h),}
\end{equation*}
omitting \(h\) in the first configuration. Here \(w\) is the wild part
of the source different. The formula for \(W\) follows from \eqref{calc:84c} by transitivity
of the different. Keep the hypotheses that supply \eqref{calc:25}, the
source scalar solution and the quadratic correction. The
following bounds suffice for transporting the whole signed comparison:
\begin{equation}\label{calc:102b}
\fitmath{.86\linewidth}{{\qquad s>6w,\qquad B_0\ge4j+1 .\qquad}}
\end{equation}
There are labels at \(s+8,B_0+4\), and \(h+2\) when present, over the
same fields and with the identical signed discrepancy. In the
reverse direction the corresponding prescription is \eqref{calc:23}. In
particular all tuples covered by \eqref{calc:102b} and \eqref{calc:22} can be raised to the
high range with the depth gaps unchanged.

The argument uses the cubic terms of the norm on the actual stationary
support. It requires neither the logarithm nor an absolute bound on
the dyadic index to transport the endpoint integrals.

\proofstep{2}{Deep character increments on the three inputs}\hypertarget{proofstep:3549228}{} 

Write \(K=D,H,F\) for an individual input field, \(n_K=[K:F]\),
\(w_K=w,j,0\) respectively, and \(d_K=w_K/n_K\). The raw additive
character has conductor \(\pp_K^{1-w_K}\). Normalize \(v_F\)
on all fields by \(v_F(\pi)=1\), with \(\pi\) a ground uniformizer.
Let the input be ordinary at \(a\), write \(l=-v_K(a)\), and put
\begin{equation*}
\fitmath{.86\linewidth}{m_K=\lfloor l/2\rfloor+1,\qquad
 L_K=\lceil l/2\rceil-w_K .}
\end{equation*}
For the quartic and quadratic inputs \(l\) is odd, equal to \(s,B_0\);
for a scalar input of positive height \(k\) use \(l=k\). The hypotheses
on the individual inputs imply
\begin{equation}\label{calc:102d}
\fitmath{.86\linewidth}{L_K\ge1,\qquad 2L_K\ge m_K,\qquad
                  3L_K\ge l+1-w_K.}
\end{equation}
For an odd input the latter two follow from \(m_K\ge2w_K\).
For a scalar they follow directly for every positive \(k\).

For a character \(\phi\) ordinary on \(U_K^{m_K}\) at \(a\), define
the lifted coefficient \(a^+=\pi^{-2}a\) and prescribe
\begin{equation}\label{calc:102e}
\fitmath{.86\linewidth}{{\phi^+(1+\pi x)
   =\phi(1+x)\psi_K\big((\pi^{-1}-1)ax\big),
                   \qquad v_K(x)\ge L_K .
 }}
\end{equation}
Indeed the product of \(1+\pi x,1+\pi y\) corresponds to
\(x+y+\pi xy\). The quotient of the two arguments of \(\phi\) is
\begin{equation*}
\fitmath{.987\linewidth}{1+\frac{(\pi-1)xy}{(1+x)(1+y)} .}
\end{equation*}
Its increment has grade at least \(2L_K\ge m_K\). Its quadratic
part cancels the additive term \((1-\pi)axy\) in \eqref{calc:102e}. The remaining
terms have grade at least \(3L_K-l\ge1-w_K\), so \eqref{calc:102e} is multiplicative.
Extend this character of \(U_K^{L_K+n_K}\) to \(K^\times\). Its law
on \(U_K^{m_K+n_K}\) is ordinary at \(a^+\). Conversely \eqref{calc:23} on
\(U_K^{L_K}\) is the inverse prescription. The same estimates prove
multiplicativity in the inverse direction, since the corresponding
high input increment has grade at least \(n_K+2L_K\).

For the source apply \eqref{calc:102e} to the compact quartic label. The grade
\(L_D=(s+1)/2-w\) is exactly the one in the proved scalar translation
theorem for levels eight apart. Hence the solution set for the
correcting character is transported unchanged. Since
\(L_D\ge2w+1\ge\lceil4w/3\rceil,\)
the arithmetic label obtained using the same correction satisfies
\eqref{calc:102e} as well.

For the test lift the arithmetic line first at grade
\(L_H=(B_0+1)/2-j\). Define the upper compact label by dividing this
lifted line by the original \(\mu_H\). The compact ordinary law follows
because the required midpoint \(m_H+2\) is at least \(2j+1\), the
known kernel grade of \(\mu_H\). This construction does not require
the correction to vanish at \(L_H\), which can be as small as \(j+1\).
The verification of the lifted quadratic pair is given below.

\proofstep{3}{Local support in each target field}\hypertarget{proofstep:3552145}{} 

Let \(M\) be a totally ramified target with \(n_M=[M:F]\),
\(w_M=v_M(\mathfrak D_{M/F})-(n_M-1)\), \(d_M=w_M/n_M\).
Take a product of the preceding arithmetic or scalar input characters
pulled to \(M\) by the individual norms \(N_{M/K}\). Let its raw
coefficient \(z\) be the sum of the embedded \(a\)'s, and assume its
depth \(t_M=-v_F(z)\) is the maximum of their depths. In the present
applications the distinct depths ensure this equality. First consider
\begin{equation}\label{calc:102f}
\fitmath{.86\linewidth}{t_M>4d_M .}
\end{equation}
For \(M=E\) this says exactly \(t>W/2\), automatic when \(j\le w/2\)
because \(W\le3w\) and \(t\ge s/4>3w/2\). For \(M=H\) it is
\(t_M>2j\), automatic when the test coefficient participates.
For \(M=F\) it just says \(t_M>0\).

Put \(l_M=n_M t_M\). The two stationary cutoffs on \(M\) are
\begin{equation}\label{calc:102g}
\fitmath{.86\linewidth}{m_M=\lfloor l_M/2\rfloor+1,\qquad
 L_M=\lceil l_M/2\rceil-w_M,\qquad
 \ell=L_M/n_M\ge t_M/2-d_M .}
\end{equation}
The inequalities \(2\ell>t_M/2\) and \(4\ell>t_M\) follow from
\eqref{calc:102f}. On \(U_M^{m_M}\) every norm increment has normalized valuation
strictly larger than \(t_M/2\), hence belongs to the corresponding
ordinary group. Terms of degree two or higher have normalized order
strictly larger than \(t_M\). Thus the product is ordinary at \(z\)
there. Its exact conductor exponent is \(l_M+1-w_M\), because the
last nontrivial grade \(l_M-w_M\) belongs to this ordinary group by
\(L_M\ge1\). The same statements apply after the shift \(t_M\mapsto t_M+2\), for which \(m_M,L_M\) both increase by \(n_M\).

\proofstep{4}{Joint cutoff for \(j>w/2\)}\hypertarget{proofstep:3553817}{} Suppose \(j>w/2\).  In this case
\(W=w+4j\), \(j_D=4j-w>w\), and \(w_H=W-4j=w\).
For \(M=E\), replace \eqref{calc:102f}--\eqref{calc:102g} by the exact grades
\begin{equation}\label{calc:102h}
\fitmath{.86\linewidth}{{m_E=4t-w+1,\qquad
 L_E=8t+1-W-m_E=4t-4j,\qquad
 \ell=L_E/8=t/2-j/2 .
 }}
\end{equation}
Here \(4t\) is integral. Since \(t\ge B_0/2>2j\),
\(\ell>t/4>0\), and
\(\ell+d_E=t/2+w/8\ge t/2\). The two grades satisfy
\(L_E\le m_E\) and each increases by eight under the common lift.

It remains to check the ordinary law at this earlier grade.
If \(y\in\pp_E^{m_E}\), write \(r=v_F(y)>t/2-w/8\).
The three traces to \(D,H,F\) have gains \(j_D/8,w/8,W/8\)
respectively by their trace ideals. Thus every first coefficient has
order strictly greater than \(t/2\). Terms of degree at least two
have order at least \(2r>t-w/4>t/2\), so every norm increment is in
the appropriate ordinary input group. For the pullbacks from \(D,H\)
the quadratic terms are killed since
\(2r>t-w/4>t-j/2 .\)
For the ground scalar, the exact tower formula is
\begin{equation*}
\fitmath{.987\linewidth}{e_{2,E/F}(y)=\Tr_{D/F}(N_{E/D}y)
                    +e_{2,D/F}(\Tr_{E/D}y).}
\end{equation*}
The first term has order at least \(2r+w/4\), the second at least
\(2r+j_D/4\) already by the elementary valuation of its conjugate
products. Both are strictly greater than \(t\). Every term of degree
at least three has order at least \(3r>t\), since \(t>3w/2\).
This proves the ordinary law at \(m_E\). As before \(L_E\ge1\) confirms
the exact conductor, and \eqref{calc:102h} is the stationary support by trace
duality. No assumption \(t>W/2\) is needed in this case.

For both choices of cutoff the proof below uses precisely
\begin{equation*}
\fitmath{.987\linewidth}{\ell>t_M/4,\qquad \ell+d_M\ge t_M/2,\qquad
 L_M=l_M+1-w_M-m_M .}
\end{equation*}
The tame or wild different only enters through the precise trace gain.
For every input \(K\subset M\), transitivity gives
\begin{equation*}
\fitmath{.987\linewidth}{\frac{v_M(\mathfrak D_{M/K})-([M:K]-1)}{n_M}=d_M-d_K .}
\end{equation*}
The trace-ideal formula consequently gives
\begin{equation}\label{calc:102i}
\fitmath{.86\linewidth}{v_F(\Tr_{M/K}y)\ge v_F(y)+d_M-d_K .}
\end{equation}
For \(v_M(x)\ge L_M\), write \(S_r=e_{r,M/K}(x)\). Then
\begin{equation}\label{calc:102j}
\fitmath{.86\linewidth}{\begin{aligned}
 v_F(S_1)&\ge\ell+d_M-d_K\ge t_M/2-d_K,\\
 v_F(S_r)&\ge r\ell\qquad(r\ge2),\\
 v_F(S_3)&\ge3\ell+d_M-d_K>t_M-d_K .
 \end{aligned}}
\end{equation}
The last inequality follows from the exact Newton identity
\begin{equation*}
\fitmath{.987\linewidth}{3S_3=S_2\Tr x-S_1\Tr(x^2)
                                  +\Tr(x^3).}
\end{equation*}
Here 3 is a unit, and each term on the right has the gain \eqref{calc:102i}
in one trace. This is the key improvement over a common cubic
bound without trace gain. If the relative degree is less than three
take \(S_3=0\).

\proofstep{5}{Norm commutation on the support}\hypertarget{proofstep:3556871}{} 

For the same \(x\) put
\begin{equation*}
\fitmath{.987\linewidth}{T_x=\sum_{r\ge1} S_r,\qquad
 X_x=\sum_{r\ge1}\pi^{r-1}S_r .}
\end{equation*}
Thus \(N(1+x)=1+T_x\) and \(N(1+\pi x)=1+\pi X_x\).
The first two inequalities of \eqref{calc:102j} show that both \(T_x,X_x\) have
\(K\)-grade at least \(L_K\), rounding \(t_M/2-d_K\) up in the
\(K\)-valuation and using \(t_M\ge l/n_K\).
Their difference has normalized order at least \(2\ell>t_M/2\), so
the ordinary character law applies to
\((X_x-T_x)/(1+T_x)\).

Compare \(\phi^+(N(1+\pi x))\) with
\(\phi(N(1+x))\psi_M((\pi^{-1}-1)ax)\). Their quotient is the
raw \(K\)-character of \(a\) times the following expression in the
additive argument:
\begin{equation}\label{calc:102k}
\fitmath{.86\linewidth}{\begin{aligned}
 &\frac{X_x-T_x}{1+T_x}+(\pi^{-1}-1)(X_x-S_1)\\
 &\hspace{5mm}=
     \sum_{r\ge3}(\pi^{r-2}-1)S_r
          -\frac{(X_x-T_x)T_x}{1+T_x}.
 \end{aligned}}
\end{equation}
The quadratic coefficient has cancelled exactly. The cubic summand
has order \(>t_M-d_K\) by \eqref{calc:102j}; every higher one has order
\(\ge4\ell>t_M\). The last product has order at least
\(2\ell+\min(\ell+d_M-d_K,2\ell)>t_M-d_K.\)
After multiplication by \(a\), all these orders exceed \(-d_K\),
so the \(K\)-grade is at least \(1-w_K\). Therefore the quotient is
one, and multiplying over the inputs gives the exact support identity
\begin{equation}\label{calc:102l}
\fitmath{.86\linewidth}{\Phi_M^+(1+\pi x)
     =\Phi_M(1+x)\psi_M((\pi^{-1}-1)zx),
                     \qquad v_M(x)\ge L_M .}
\end{equation}
This calculation also works for a single input without a norm.

\proofstep{6}{Preservation of normalized Tate factors under lifting}\hypertarget{proofstep:3558551}{} 

We use \(K_M(\Phi,z)=w_M(\Phi)\Phi(z)\psi_M(-z)\) as in \eqref{calc:23}--\eqref{calc:25}.
Summation over the ordinary subgroup \(U_M^{m_M}\) in the Tate shell
restricts the remaining unit to \(1+x\) with \(v_M(x)\ge L_M\):
the orthogonality threshold is exactly
\(l_M+1-w_M-m_M=L_M\). At the lifted coefficient the two grades are
\(L_M+n_M,\ m_M+n_M\). Multiplication by \(\pi\) identifies their
finite additive quotients. The residual phases agree term by term by
\eqref{calc:102l}:
\begin{equation*}
\fitmath{.987\linewidth}{\Phi_M^+(1+\pi x)^{-1}\psi_M(\pi^{-2}z\,\pi x)
       =\Phi_M(1+x)^{-1}\psi_M(zx).}
\end{equation*}
Thus with the same normalized Haar convention,
\begin{equation}\label{calc:102m}
\fitmath{.86\linewidth}{K_M(\Phi_M^+,\pi^{-2}z)=K_M(\Phi_M,z).}
\end{equation}
The unitary normalization removes positive shell factors, and
unramified absolute-value twists may be separated first. No formula
for a logarithmic Gaussian is used in this step.

\proofstep{7}{Identification of the lifted rank-two test}\hypertarget{proofstep:3559563}{} 

Let \(\lambda_0,\xi_0\) be the quadratic compact and arithmetic
labels, with \(\mu_H=\xi_0/\lambda_0\) and
\(\mu_H|_{F^\times}=\kappa_{H/F}\). Construct \(\xi_0^+\) by
\eqref{calc:102e} and put
\[
 \lambda_0^+=\xi_0^+/\mu_H,\qquad
 c^+=\pi^{-2}c,\qquad B_0^+=B_0+4.
\]
Both ordinary laws hold at the required upper midpoint as verified
above. The line \(\xi_0^+\) has Swan \(B_0^+-j\) by its ordinary
law and the trace conductor. Its induction has odd Swan \(B_0^+>2j\).
A reducible induction in that range would have even Swan, so the
induction is irreducible. The determinant is the compact central
character by the restriction of \(\mu_H\).
The standard factor discrepancy is
\(\lambda_{H/F}K_H(\xi_0^+,c^+)/\mu_H(c^+)\). Equation \eqref{calc:102m}
and \(\mu_H(\pi^2)=1\) identify it with the old discrepancy, which
is one.

For clarity, apply the same scalar-test argument as in the
verification of \eqref{calc:23}--\eqref{calc:25}, checking here that no high-conductor
bound in that argument is needed. Write \(b=B_0^+\) and take a
scalar test of height \(k^+\). If \(b-2k^+>2j\), the ordinary
subgroup of grade \((b+1)/2\) on \(H\) has residual grade
\((b+1)/2-j\ge k^++1\). On that residual subgroup the norm pullback
is ordinary at its ground coefficient (or trivial for a tame test),
and the unit endpoint is killed by \(\mu_H\) because it has grade
\(b-2k^+\ge2j+1\). The lower comparison follows from the standard
one. If \(2k^+-b>2j\), the ordinary subgroup for the norm-pulled
scalar at grade \(k^++1\) has residual grade
\(k^+-j\ge(b+1)/2\). The original inducing line is ordinary there.
Here \(k^+>2j\), so the stable permutation reference \(1+\kappa\)
gives \(\kappa(a^+)^{-1}\), cancelling the ground correction on the
scalar coefficient \(a^+\). The other unit endpoint has grade
\(2k^+-b\ge2j+1\), hence is killed by \(\mu_H\). These are exactly
the two far scalar comparisons in the argument following \eqref{calc:24}.

For a remaining height \(|2k^+-b|\le2j\), put
\(k=k^+-2,\qquad a=\pi^2a^+ .\)
In fact \(k\ge j+1\), since \(b\ge4j+5\) and
\(2k^+\ge b-2j\). Take the upper scalar \(\eta^+\) ordinary at
\(a^+\) on grade \(\lfloor k/2\rfloor+2\). On
\(v_F x\ge\lceil k/2\rceil\) prescribe
\[
 \eta(1+x)=\eta^+(1+\pi x)
       \psi_F\big((1-\pi^{-1})ax\big).
\]
The inverse calculation of \eqref{calc:102e} makes this a character.
For \(v_F x\ge\lfloor k/2\rfloor+1\) the exponent becomes
\(\pi^{-1}ax+(1-\pi^{-1})ax=ax\). Thus every extension has
height \(k\), including at the first admissible grade.
Both scalar heights have the same position relative to the core
since \(2k-B_0=2k^+-b\).
The target \(H\) for the twisted pair has
\(t_H=\max(B_0/2,k)>2j,\)
and for its scalar reference the target \(F\) has \(t_F=k>0\).
Thus \eqref{calc:102m} applies to both targets. In the lower scalar range the
discrepancy is
\begin{equation*}
\fitmath{.987\linewidth}{\lambda_{H/F}\,
     K_H(\xi_0(\eta\circ N_{H/F}),c+a)/\mu_H(c+a).}
\end{equation*}
In the upper range it has the additional denominator
\(K_F(\eta,a)^2\). The same formulas hold at the lifted coefficients.
Equation \eqref{calc:102m} preserves both numerators and the possible denominator.
The shifted correcting-character argument differs by the ground
square \(\pi^{-2}\). Therefore every remaining signed scalar test
agrees as well. The rank-two correspondence characterized by these
tests identifies \(\lambda_0^+\) and the constructed induction as a
genuine pair.

\proofstep{8}{Rank-two discrepancy and iteration}\hypertarget{proofstep:3562827}{} 

In the odd case the two field coefficients become
\(\pi^{-2}\beta,\pi^{-2}c\). For the scalar-leading case also lift
the scalar input of height \(h\) by \eqref{calc:102e}. In both cases use
\(z_T=c\) or \(q+c\) respectively, and \(z=\beta+z_T\).
The numerator in \eqref{calc:25} is the joint \(K_E\) covered by \eqref{calc:102m}, now
with the cutoff \eqref{calc:102h} when \(j>w/2\). In the scalar-leading multiplier
the additional \(K_H\) is covered by \eqref{calc:102m} with
\(t_H=h>B_0/2>2j\). The normalized endpoint factors are therefore
identical over the original field. The two norm arguments in \eqref{calc:25}
change by \(\pi^{-4}\) and \(\pi^{-8}\), and the extra multiplier
uses the change \(z_T\mapsto\pi^{-2}z_T\). The restrictions of both
corrections to the ground group are quadratic, so these changes
have no effect. The induction constants are unchanged throughout.
Consequently
\begin{equation}\label{calc:102n}
\fitmath{.86\linewidth}{{\mathcal R_F(s,B_0,h)=\mathcal R_F(s+8,B_0+4,h+2)
 }}
\end{equation}
with the height omitted for an odd test. This is equality of the
genuine signed discrepancies, including the ordinary labels just
constructed.

The field data \(D,H,w,j,W\) are fixed. The two coefficient depths
and any dominating scalar depth all increase by two. Every inequality
in \eqref{calc:102b} persists, and the gaps in \eqref{calc:22} remain unchanged. Iterating
until \(s+8r>320(e+1)\) identifies the original sign with the high
one. Hence a high-conductor sign theorem in either configuration
descends to every tuple of that configuration satisfying \eqref{calc:102b}.
For the complete remaining rank-two problem already reduced to \eqref{calc:22},
the bound \(s>\max(6w,24e)\) supplies \(B_0\ge4j+1\) automatically.
The transport argument by itself does not assert that the still
smaller tests admit the same inducing-field presentation.

\proofstep{9}{Exhaustion of ramified quadratic cores and their translates}\hypertarget{proofstep:3564791}{} 

For each odd minimal core with \(B_0\ge4j+1\) the common coefficients and the correction used in \eqref{calc:25} exist by the rank-two argument recalled before \eqref{calc:18}. Formula \eqref{calc:25} itself follows from the two compact resultant identities, induction and the definition of \(K_M\); no logarithm or high-conductor approximation occurs in that quotient. If the scalar height is below the core depth, absorb the character in the odd test; the inducing field is unchanged. If the height is above the core but below \(s/4\), move it to the source as in \eqref{calc:20}. These two changes preserve the minimum conductor and the hypotheses. What remains has exactly one of the two shapes treated above. The high comparison \eqref{calc:101a} applies to the raised pair, regardless of whether it is in \eqref{calc:22} or in an already proved outer range. Hence \eqref{calc:102n} proves the assertion for every such core.

For any other ramified induced odd core \(B_0\le4j-1\le8e-1\). For a primitive core \(B_0\le6e-1\). For \(s\ge24e-3\), \(3B_0\le s\) in either case, so \eqref{calc:19} covers all translates, including equality. The unramified inductions and scalar twists are already covered, and reducible generic tests follow by multiplicativity. The inverse used here is the fixed-coefficient inverse of
Proposition~\ref{calcs:D1.55}. No assertion about changing the
presentation is needed.
\end{proof}

\section{Comparison of the compact and arithmetic fields}\label{sec:group-D1.51}\runningguide{Part \thepart\quad\S\thesection\qquad Comparison of the compact and arithmetic fields}

The two quadratic fields in the calculation have different origins.
One is obtained from the ordinary character of the type and the
other from restriction of the Weil parameter. We compare the
coefficients before identifying the stationary quotients.

\subsection{Separation of the two quadratic fields}

\begin{proposition}[Separated comparison of two quadratic fields]\label{calcs:D1.51}
For the same quartic family, let an induced quadratic core have odd Swan conductor \(3j\le b\le4j-1\), and put \(k=\max(s/4,\Sw\chi)\). Its scalar translate has the signed comparison if \(4k-2b>2j\), even when the compact and arithmetic quadratic fields differ. In particular all required factors agree for \(s>6w\) and \(s\ge20e-1\).
\end{proposition}
\begin{proof}
\proofstep{1}{Two-field comparison for smaller ramified quadratic cores}\hypertarget{proofstep:3566726}{}  Let \(T_0=\Ind_{H_A/F}\xi\) have odd
Swan conductor \(b\), where \(H_A/F\) is ramified quadratic of
break \(j\). Write \(h=\Sw\chi\), \(k=\max(s/4,h)\) and assume
\begin{equation}\label{calc:103a}
\fitmath{.86\linewidth}{{3j\le b\le4j-1,\qquad g=4k-2b>2j.}}
\end{equation}
We use the shifted quartic coefficient on both sides of the scalar
height \(s/4\). First we derive the estimates for the two quadratic
fields from the rank-two standard comparison. We then check the
arithmetic support and the quartic correction.

Let \(c_A\) be a true ordinary coefficient for \(\xi\) over \(H_A\) and \(c_N\) the compact coefficient in its compact field \(H_N\), with compact label \(\lambda_N\). Set \(p_i=\Tr c_i,\ n_i=Nc_i\) for \(i=A,N\), \(\Omega=\det T_0\), \(q_0=\lfloor b/4\rfloor,\ t=b/2\); write \(\Delta\) for compact minus arithmetic. The rank-two standard comparison at small scalar twists gives
\begin{equation}\label{calc:103c}
\fitmath{.86\linewidth}{v_F(n_i)=-b,\quad v_F(p_i)\ge(j-b)/2,\quad
 v_F(\Delta p)\ge-j,\quad v_F(\Delta n)\ge q_0+1-b .}
\end{equation}
The trace ideal in \(H_A\) gives the bound on \(p_A\).
Both restrictions are ordinary on \(U_F^{j+1}\), where
\(\kappa_{H_A/F}\) is trivial. Their equality gives
\(v_F(\Delta p)\ge-j\), sufficient for \(p_N\) since \(b\ge3j\).
A scalar of height at most \(q_0\) kills the determinant increment
on the compact ordinary group. On the arithmetic residual grade
\(L=\lceil(b-j)/2\rceil\ge j\), the trace and quadratic norm have
grades at least \(j>q_0\). Hence the two standard quotients read
the inverse scalar values at \(n_N,n_A\). Character separation
gives the norm congruence, using tame characters for \(j=1,b=3\).

\proofstep{2}{Relative factors with a common quartic anchor}\hypertarget{proofstep:3569007}{} 

For the ordinary scalar coefficient \(a\) of \(\chi\) (zero in height zero) put
\begin{equation*}
\fitmath{.987\linewidth}{z=\beta+a,\quad B=z^{-1},\quad S=4k,\quad
 \Gamma=\Lambda(\chi\circ N_D),\quad \nu=\theta(\chi\circ N_D).}
\end{equation*}
The two labels over \(D\) are ordinary at \(z\) on grade \(\lceil S/2\rceil\) as in \eqref{calc:19}--\eqref{calc:21}. Write \(U_i=1+p_i B+n_i B^2,\ Z(X)=N_D(1+BX)\). Both products with \(c_i\) are taken over the corresponding quadratic field, which need not be the same for the two evaluations. Divide each pair root by the square of its scalar-twisted quartic standard root. These two reference roots agree. The compact relative factor is
\begin{equation}\label{calc:103d}
\fitmath{.86\linewidth}{\frac{\psi_F(4p_N)}
       {\Gamma(U_N)\,\Omega(N_D z)\,\lambda_N(Z(c_N))}.}
\end{equation}
For \(h<s/4\) this is the lower resultant on the twisted source, since \(k>t\). For \(h>s/4\) the exact norm multiplication giving \eqref{calc:21} uses only the compact data. The standard scalar quotient at \(a+p_N,a\) is
\begin{equation*}
\fitmath{.987\linewidth}{\frac{w_F(\Pi\chi\Omega)}{w_F(\Pi\chi)}
  =\psi_F(4p_N)\Gamma(1+p_N/z)^{-1}\Omega(N_D(z+p_N))^{-1}.}
\end{equation*}
Here \(h>t\) puts \(\Omega\) in its ordinary range at the scalar midpoint, by restriction of the compact label. Both ground heights are \(h\); the ground scalar quotient is the rank-one shell used in \eqref{calc:21}. Multiplying the exact resultant divided by the two standard factors by this quotient gives \eqref{calc:103d}, since \((1+p_N/z)(1+n_N/(z(z+p_N)))=U_N\). This derivation requires no common inducing field.

For the arithmetic calculation let \(E=DH_A,\ j_D=\max(j,4j-w),\ W=2w+j_D,\ a_0=\min(j_D,w-1)\). The pullback \(\nu_E\) is ordinary at \(z\) on grade \(S-a_0\): the trace to \(D\) has grade at least \(\lceil S/2\rceil\), and the quadratic norm has grade \(>S-w\). Its residual grade is \(S+1-W+a_0\). For \(\xi\) we use only the norm calculation in the proof of
\eqref{calc:18}. At grade \(2(b-j)+1\) the trace to \(H_A\)
has grade at least \(\lfloor(b-j)/2\rfloor+1\) by the quartic
different, and the higher norm terms have grade \(>b-j\).
Thus the pullback is ordinary at \(c_A\) there, without the
common quadratic coefficient required in that lemma. For this second group to contain the first residual group one needs
\(g\ge W-a_0-2j=\max(2w-2j,w+j_D+1-2j).\)
This holds because \(g\ge2j+1\), \(6w<S=g+2b\le g+8j-2\), and \(w+j_D=\max(w+j,4j)\). The ordinary subgroup is contained in the residual group since \(2a_0\le W-1\).
For clarity, put \(u=c_A/z\), of grade \(2g\) in \(E\).
Writing the two variables as \(z(1+y)\) and \(z(1+u+y)\)
on this residual lattice, the extra unit in the first character is
\[
 \frac{1+u+y}{(1+u)(1+y)}
   =1-\frac{uy}{(1+u)(1+y)}.
\]
Its increment has grade at least \(S-a_0\), since
\(2g\ge 2W-2a_0-4j\ge W-2a_0\) by \(W\ge4j\). The two linear terms cancel
modulo the conductor ideal because \(v_E(c_A y^2)\ge1-W\). The residual grade on \(D\) is \(\lfloor S/2\rfloor+1-w>j_D\): indeed \(S>8j\) and \(S>6w\). Thus the \(\kappa_{H_A/F}\)-twisted reference contributes exactly \(\kappa_{H_A/F}(N_D z)^{-1}\). It cancels the same character in \(\xi|_{F^\times}=\Omega\kappa_{H_A/F}\). The exact Tate quotient of \eqref{calc:18}, with its induction constants cancelled in relative dimension zero, is therefore
\begin{equation}\label{calc:103e}
\fitmath{.86\linewidth}{\frac{\psi_F(4p_A)}
       {\nu(U_A)\,\Omega(N_D z)\,\xi(Z(c_A))}.}
\end{equation}
The increments in \(U_A\) have \(D\)-grades at least \(g+2j,2g\). Both exceed \(4w/3\), since \(6w<g+8j\) and \(g>2j\). Thus \(\nu(U_A)=\Gamma(U_A)\). This is where the corrected quartic label enters.

\proofstep{3}{The two-field correction}\hypertarget{proofstep:3572161}{} 

The rest of the two-field argument depends only on \(k>(b+j)/2\), the ordinary range \(>k/2\) on \(D\), and \(v_F(e_{m,D/F}(B))\ge mk\). We record the cancellation to include the scalar-leading case. Write \(A=\Tr_D B\). By \eqref{calc:103c}, \(v_F(U_i-1)>j\). The two increments in \(U_N-U_A\) have orders at least \(k-j,2k+q_0+1-b\); both exceed \(k/2\). Linearizing and discarding the denominator of order \(>j\) relative to one gives
\begin{equation}\label{calc:103f}
\fitmath{.86\linewidth}{\Gamma(U_N/U_A)=\psi_F(4\Delta p+A\Delta n).}
\end{equation}
Write \(Z(c_i)=\ell_i-n_i z_i/c_i=\ell_i(1+x_i/c_i)\) by reducing powers using \(c_i^2=p_i c_i-n_i\), with \(x_i=-n_i z_i/\ell_i\). Put \(x=x_N,\ d_0=\ell_N-\ell_A,\ d_1=n_Nz_N-n_Az_A\). The estimates are
\begin{equation*}
\fitmath{.987\linewidth}{\begin{gathered}
 v_F(\ell_i-1)>j,\qquad v_F(z_i-A)>k+j,\qquad
 v_Fd_0\ge k-j,\qquad v_F(z_N-z_A)\ge2k-j,\\
 v_Fd_1\ge k+q_0+1-b.
\end{gathered}}
\end{equation*}
Indeed each occurrence of \(p_i\) costs one power of \(B\), and \(n_i\) two, so both have weighted order \(>j\). Each difference costs at least \(k-j\) after these powers. The coefficient \(z_i\) has an extra power of \(B\). For the last estimate use \(k-j>q_0+1\), which follows from \(k>(b+j)/2\) and the integer inequality \((b-j)/2\ge\lfloor b/4\rfloor+1\) for odd \(3j\le b\le4j-1\). For \(j\ge3\) the latter follows from \(b/4-j/2\ge3/4\) and \(b/4-\lfloor b/4\rfloor\ge1/4\); the two smaller breaks force \(b=3,7\), respectively.

Choose a scalar character \(\eta\) ordinary at \(x\), trivial if \(x\) is integral. Its positive height is at most \(b-\lceil k\rceil<(b-j)/2\). On the arithmetic residual lattice of grade \(L\), the trace has
grade at least \(\lceil(L+j)/2\rceil\) and the quadratic norm
has grade at least \(L\). Thus the pullback has phase
\(\psi_{H_A}(xy)\) on \(1+y\) there. At the ordinary grade
\(\lfloor(b-j)/2\rfloor+1\) the coefficient becomes \(c_A+x\),
of the same valuation as \(c_A\). The normalized residual sums
agree term by term. In particular the arithmetic standard quotient
is
\[
 \frac{\psi_F(2x)}
 {\xi(1+x/c_A)\,\eta(n_A+xp_A+x^2)}.
\]
The compact quotient has the same form with \(N,\lambda_N\),
since the determinant on the period-two ordinary group shifts
the coefficient by \(x\). Equate these quotients and use
\(\lambda_N(\ell_N)=\xi(\ell_N)\), since
\(v_F(\ell_N-1)>j\). This gives
\begin{equation}\label{calc:103g}
\fitmath{.86\linewidth}{\frac{\lambda_N(Z(c_N))}{\xi(Z(c_A))}
 =\xi\!\left(1+\frac{d_0-d_1/c_A}{Z(c_A)}\right)
     \eta\!\left(\frac{n_A+xp_A+x^2}{n_N+xp_N+x^2}\right).}
\end{equation}
The numerator inside the first increment is simply the difference between \(\ell_N(1+x/c_A)\) and \(Z(c_A)\).

That increment has order \(>(b-j)/4\), and \(v_F(c_A d_0-d_1)\ge-j/2\). The denominator can be dropped in the phase since \(v_F(Z(c_A)-1)>j/2\). The trace \(p_A d_0-2d_1\) has positive order by \(k>(b+j)/2\) and \(e+k+q_0+1-b>0\), the latter following from \(e\ge j/2,\ b<4j\). Thus the first factor is one. In the second the increment has order at least \(q_0+1\), in the ordinary range. In the linear exponent the denominator may be replaced by \(n_N\), since \((xp_N+x^2)/n_N\) has order \(>j\) and \(k+q_0+1-b\ge-j/2\). The term \(x^2\Delta p/n_N\) has order at least \(2k-b-j>0\). As \(x/n_N=-A\) modulo terms of order \(>k+j\), the second factor is \(\psi_F(A\Delta n)\). Its square is one by \(e+k+q_0+1-b>0\). Equations \eqref{calc:103f} and \eqref{calc:103g} now make \eqref{calc:103d} and \eqref{calc:103e} equal. Distinct slopes give the same conductor and trivial Euler factors.

For exhaustion choose an inducing field of least break \(j\) for each ramified induced minimal core. The restriction argument immediately before Proposition~\ref{calcs:D2.16} gives \(3j\le b\). Indeed if \(b<3j\), the conjugate ratio has break at most \(\max(0,b-2j)<j\). It descends uniquely at that bound, giving a nontrivial quadratic self-twist of smaller break. When \(b\ge4j+1\) apply Proposition~\ref{calcs:D1.50}
under \eqref{calc:102b}. Otherwise \(b\le4j-1\le8e-1\). If \(s\ge20e-1\) then \(4k-2b\ge s-2b\ge4e+1>2j\). Primitive cores and their translates are already covered by \eqref{calc:19}, and the other cases by the earlier scalar and unramified results. This completes the comparison with the existing inverse.
\end{proof}

\begin{proposition}[Primitive quadratic cores by tame comparison]\label{calcs:D1.52}
For a quartic defining field without a quadratic intermediate field and odd \(s>6w\), let a primitive quadratic core have odd Swan conductor \(b\). A scalar translate of height \(h\) has the full signed comparison whenever \(3\max(s/4,h)>2b\). Thus every primitive test and translate is covered when \(s\ge16e-1\).
\end{proposition}
\begin{proof}
\proofstep{1}{Primitive quadratic tests via a tame cubic field}\hypertarget{proofstep:3576650}{}  Write \(T_0\) for the primitive
core and \(k=\max(s/4,h)\). Assume \(3k>2b\). As in
\eqref{calc:103a}, we use the same quartic coefficient on both
sides of the scalar threshold. This avoids reflecting the quartic
or constructing an automorphic base change.

We may suppose \(3b>s\) by \eqref{calc:19}. Take the tame cubic
field \(K/F\) of the primitive calculation in
Proposition~\ref{prop:tamelabel}, with \(r=e(K/F)=1\) or \(3\).
Thus \(T_{0,K}=\Ind_{H/K}\xi\), where \(H/K\) is ramified
quadratic, say of break \(j\) and involution \(\sigma\).
The projective wild four-group has a single positive jump,
since the ground action permutes its three involutions transitively.
After tame restriction the jump is therefore \(j\), as seen on
the quadratic quotient. Restriction to \(H\) leaves the last
nontrivial subgroup at the same jump, since
\(\psi_{H/K}(j)=j\) for the inverse Herbrand function.
Consequently the eigenvalue ratio \(\xi^\sigma/\xi\) has break \(j\).

Put \(m=\Sw_H\xi=rb-j\). For \(u\in U_H^i\), \(i>0\),
one has \(\sigma(u)/u\in U_H^{i+j}\), and the induced map
on these graded quotients is onto for odd \(i\), by expanding
\(u=1+a\varpi_H^i\) with \(a\) a residue representative in \(K\).
Thus \(m\ge2j\), and at the odd index \(m-j=rb-2j\)
the ratio is nontrivial. Hence \(m=2j\) and \(rb=3j\).
In particular \(j\) is odd and \(j\le2v_K(2)\).

Use \(\psi_K=\psi_F\Tr_{K/F}\). With \(c_N,p_N,n_N,\lambda_N\) the ground compact data, and \(c_A,p_A,n_A\) the arithmetic data over \(K\), it gives
\begin{equation}\label{calc:104b}
\fitmath{.86\linewidth}{v_K p_i\ge-j,\qquad v_K n_i=-3j,\qquad
 v_K\Delta p\ge-j,\qquad v_K\Delta n>-9j/4 .}
\end{equation}
Indeed Proposition~\ref{prop:tamelabel} supplies the same ordinary
compact coefficient \(c_N\) for the rank-two correspondent over
\(K\). Its quadratic field remains quadratic by coprimality,
so its trace and norm are still \(p_N,n_N\). Apply
\eqref{calc:103c} over \(K\) with \(b\) there equal to \(3j\).
The last bound is \(\lfloor3j/4\rfloor+1-3j>-9j/4\).
We also record the leading trace difference for later use.
Take an ordinary coefficient \(\alpha\) for \(\kappa_{H/K}\)
on orders \(>j/2\). On ground units over \(K\) of grade
\(\lfloor3j/4\rfloor+1\), the compact label is ordinary
at \(p_N\), since scalar matrices have twice that grade in
the compact chain. On the same units the inducing line is
ordinary at \(p_A\), since their grade in \(H\) is at least
\(j+1\). As \(\det T_{0,K}=\kappa_{H/K}\xi|_{K^\times}\),
trace duality gives
\[
 v_K(p_N-p_A-\alpha)\ge-\lfloor3j/4\rfloor .
\]
This uses only the rank-two standard correspondence over \(K\).
In particular no quartic compact lift is needed.

Write \(R=DK\), \(E=RH\), \(w_R=rw\), \(k'=rk,\ S=4k'\). The wild action on the four embeddings over \(K\) is unchanged with break \(rw/3\); \(R/K\) is totally ramified and \(R/D\) is tame. Here \(j>rw/3\) since \(b>s/3>2w\). The quadratic field therefore leaves the full quartic wild image at its original break, so \(E/H\) is totally ramified with wild different \(w_R\), and \(j_R=4j-w_R\) for \(E/R\). This argument is valid even if \(R/K\) has acquired an intermediate quadratic field. The hypotheses of the arithmetic support calculation in \eqref{calc:103a} are
\(S>6w_R,\qquad g=S-6j>2j,\qquad k'>2j .\)
Indeed \(S\ge rs>6w_R\), and \(3k>2b\) gives
\(k'=rk>2rb/3=2j\), hence \(S>8j\).

Keep the original \(z,\Gamma,\nu\) from \eqref{calc:103a} and pull the field labels to \(R\) by norm. Their coefficient is \(z\) on \(U_R^{\lceil S/2\rceil}\): the tame trace reaches grade \(\lceil2k\rceil\) on \(D\), and higher terms have grade at least \(4k\), above the field-label Swan \(4k-w\). The Swan after restriction is \(S-w_R\). In particular the arithmetic calculation of \eqref{calc:103e} applies with \(D\) there replaced by \(R\). For \(U_A=1+p_A/z+n_A/z^2\), both increments have \(R\)-grade greater than \(4w_R/3\). Their norm to \(D\), as an increment of the norm of the unit, has grade at least \(\lceil4w/3\rceil\). Thus \(\nu_R(U_A)=\Gamma_R(U_A)\). The permutation discriminant correction need not be identified with a new one over \(K\).

Compare this arithmetic relative root over \(K\) with the cube of \eqref{calc:103d}. The unit \(U_N\) lies in \(D\), hence \(\Gamma_R(U_N)=\Gamma(U_N)^3\). The norm polynomial \(Z(X)=N_{R/K}(1+X/z)\) has the original ground coefficients; \(N_{R/K}z=N_{D/F}z\). The determinant character on a ground element over \(K\) is \(\Omega^3\), and \(\psi_K\) on a ground argument is \(\psi_F^3\). The quartic calculation \eqref{calc:103f} applies over \(K\) by \eqref{calc:104b}, with \(A=\Tr_{R/K}(1/z)\).

To justify \eqref{calc:103g} in this situation, \(x=x_N\) and \(\ell_N\) are ground elements. The scalar \(\eta\) chosen there has height satisfying \(r h_x\le3j-\lceil k'\rceil<j\) when positive. Its pullback \(\eta_K\) has coefficient \(x\) on the true scalar midpoint by the tame norm expansion. Its norm pullback to \(H\) is trivial on \(U_H^j\): both trace and quadratic norm increments have grade at least \(j\) in \(K\). Also the linear character at \(x\) is trivial on this lattice. The Tate ratio is consequently \(\eta_K(n_A)^{-1}\).
This also equals the arithmetic standard quotient displayed before
\eqref{calc:103g}, over \(K\). Indeed \(1+x/c_A\) has increment
of \(H\)-grade \(>j\), so \(\xi(1+x/c_A)=\psi_K(2x)\), and
\(v_K((xp_A+x^2)/n_A)>j\). By tame induction in dimension zero this is the cube of the ground rank-two scalar ratio, using \cite[4.9]{DeligneHenniart} with \(\eta-1\) and the tame permutation minus three against \(T_0\), of strictly greater depth. The compact rank-two ordinary coefficient after twisting is \(c_N+x\). Thus the same cancellation giving \eqref{calc:103g} now gives
\begin{equation}\label{calc:104c}
\fitmath{.86\linewidth}{\frac{\lambda_N(Z(c_N))^3}{\xi(Z(c_A))}
 =\xi\!\left(1+\frac{d_0-d_1/c_A}{Z(c_A)}\right)
 \eta_K\!\left(\frac{n_A+xp_A+x^2}{n_N+xp_N+x^2}\right).}
\end{equation}
Here \(\kappa_{H/K}(\ell_N)=1\) since \(v_K(\ell_N-1)>j\). The estimates following \eqref{calc:103g} use only \eqref{calc:104b}, \(k'>2j\), and the ordinary laws just proved. They make the first factor one and the second \(\psi_K(A\Delta n)\). Together with \eqref{calc:103f} this proves the equality over \(K\) with the cubed compact relative factor.

Finally apply tame induction in virtual dimension zero and \cite[4.9]{DeligneHenniart} with \(T_0-2\) and the tame permutation minus three against \(Y\chi\), of slope \(k>b/2\). The arithmetic relative root over \(K\) is the cube of the ground relative root. To remove the cube first make \(\det T_0\) of two-power order by a tame and unramified scalar twist of the core and its inverse on the quartic. This is possible since the residue multiplicative group has odd order; the uniformizer value can likewise be removed. This preserves the tensor pair and the hypotheses. Now a two-power multiple of \(T_0-2\) has trivial determinant, so the arithmetic relative root has two-power order by \cite[4.2]{DeligneHenniart}. The compact relative root in \eqref{calc:103d} does too, since the remaining units are principal. Cubing is injective on those roots. Restoring the matched scalar factors proves the comparison. All translates are covered if \(3s>8b\). The uniform bound follows from \(b\le6e-1\), since \(3(16e-1)>8(6e-1)\). See \cite[\S\S4.2 and~4.9]{DeligneHenniart}.
\end{proof}

\subsection{Transport between the two fields}

\begin{lemma}[Transport between the two genuine quadratic fields]\label{calcs:D1.53}
For a primitive quartic defining field with odd \(s>6w\), an induced quadratic core of odd Swan conductor \(3j\le b\le4j-1\) has the signed comparison when the effective quartic or dominating scalar depth \(k\) satisfies \(k>2j\), and also at \(k=2j\)
when a scalar of height \(2j>s/4\) supplies that depth.
The compact quadratic coefficient is not required to generate the arithmetic inducing field.
\end{lemma}
\begin{proof}
Take the primitive quartic source of
Proposition~\ref{calcs:D1.5-533-34574} with its signed scalar
comparison at odd \(s>6w\).
The extra inequality \(s\ge24e-3\) in Proposition~\ref{calcs:D1.50}
concerns exhaustion there and is unnecessary here. Let \(T_0=\Ind_{W_H}^{W_F}\xi\) be an odd ramified
quadratic core of Swan \(b\), and let \(j\) be the break of \(H/F\).
The compact quadratic coefficient need not generate \(H\). We prove
the full signed comparison in the range
\begin{equation}\label{calc:105a}
\fitmath{.86\linewidth}{3j\le b\le4j-1,\qquad k>2j,\qquad
 k=s/4\quad\hbox{or}\quad k=h>s/4.}
\end{equation}
The first case is the minimal test. In the second the test is
\(\chi T_0\) with scalar height \(h\). Both have \(k>b/2\).
A scalar below the source depth may first be moved to the quartic,
as in \eqref{calc:20}.

Write \(q\) for the ordinary coefficient of \(\chi\) in the second case.
In the first set \(q=0,\ \chi=1\). We use
\begin{equation}\label{calc:105b}
\fitmath{.86\linewidth}{z=\beta+q,\quad B=z^{-1},\quad
 \Gamma=\Lambda(\chi\circ N_{D/F}),\quad
 \nu=\theta(\chi\circ N_{D/F}),\quad \mu_D=\nu/\Gamma,\quad
 C_\chi=K_F(\chi,q)^8}
\end{equation}
with \(C_\chi=1\) in the first case. All unlabelled valuations extend
\(v_F\). The compact character \(\Gamma\) is ordinary at \(z\) on
increments of order \(>k/2\). Indeed this is an ordinary range for
\(\Lambda\), and for the scalar the norm trace is ordinary and all
higher terms have order \(>h\).

Let \(H_A=H,\ c_A=c\) be a true arithmetic coefficient for \(\xi\) on
\(U_H^{\lfloor(b-j)/2\rfloor+1}\) relative to the raw trace character.
Let \(H_N=F[c_N]\) and \(\lambda_N\) be the field and label of the
compact quadratic type. We use
\begin{equation}\label{calc:105c}
\fitmath{.86\linewidth}{\begin{aligned}
 p_i&=\Tr c_i,\quad n_i=N c_i,\quad
 U_i=1+p_iB+n_iB^2,\qquad i=A,N,\\
 Z(X)&=N_{D/F}(1+BX),\qquad
 Z(c_i)=\ell_i(1+x_i/c_i),\quad \ell_i\in F^\times,\quad x_i\in F.
 \end{aligned}}
\end{equation}
The polynomial norm is the product over the four conjugates of \(B\).
For its indicated decomposition use the basis \(1,c_i^{-1}\).
Write \(\kappa=\kappa_{H/F},\ E=DH,\ E_N=DH_N\), using the étale
tensor product for each norm and trace. The compact factor is exactly
\begin{equation}\label{calc:105d}
\fitmath{.86\linewidth}{C_\chi\,\psi_{E_N}(z+c_N)\,
     \Gamma(z^2U_N)^{-1}\lambda_N((N_Dz)Z(c_N))^{-1}.}
\end{equation}
For the first case this is the lower resultant. For the second, insert
the compact upper scalar formula for the test into the upper
resultant. More explicitly the quadratic standard factor at \(q+c_N\)
is
\begin{equation*}
\fitmath{.987\linewidth}{K_F(\chi,q)^2\psi_{H_N}(q+c_N)
       \lambda_N(q+c_N)^{-1}\chi(N_{H_N/F}(q+c_N))^{-1}.}
\end{equation*}
This follows by writing its reference \(w_F(\chi)^2\) in normalized
endpoint form. Its fourth power restores the omitted
\((q+c_N)^4\) in the test norm argument. Transitivity places the
remaining scalar norm in \(\Gamma\), giving \eqref{calc:105d}.

The arithmetic factor by induction is
\begin{equation}\label{calc:105e}
\fitmath{.86\linewidth}{\lambda_{E/F}K_E(\Phi,z+c)\,\psi_E(z+c)\,
      \nu(z^2U_A)^{-1}\xi((N_Dz)Z(c))^{-1},\qquad
 \Phi=(\nu\circ N_{E/D})(\xi\circ N_{E/H}).}
\end{equation}
This formula uses the arithmetic field alone.

\proofstep{1}{Quadratic correction at the arithmetic endpoint}\hypertarget{proofstep:3586595}{} 

Put
\begin{equation*}
\fitmath{.987\linewidth}{m=b-j,\quad K=\lceil k\rceil,\quad
 I=\min(\lceil m/2\rceil,K-j),\quad J=m+1-I.}
\end{equation*}
For any \(x\in F\) with \(v_Fx\ge K-b\), choose a ground scalar
\(\eta_x\) ordinary at \(x\), trivial for integral \(x\).
Write
\begin{equation}\label{calc:105f}
\fitmath{.86\linewidth}{R_x=
 \frac{K_H(\xi(\eta_x\circ N_{H/F}),c+x)}{K_H(\xi,c)} .}
\end{equation}
Its value depends only on the coefficient \(x\). In fact it is the
ratio of the two finite sums on \(\pp_H^I/\pp_H^J\)
whose numerator and denominator phases are respectively
\begin{equation}\label{calc:105g}
\fitmath{.86\linewidth}{Q(v)\psi_F(-xN_{H/F}v),\quad Q(v),\qquad
       Q(v)=\psi_H(cv)/\xi(1+v).}
\end{equation}
To check the cutoffs, \(I\ge j,\ 3I>m,\ 2I\ge\lfloor m/2\rfloor+1\).
If \(b>3j\), then \(I>j\); if \(b=3j\), then \(I=j\).
For \(h_x=\max(0,-v_Fx)\) one has
\begin{equation*}
\fitmath{.987\linewidth}{h_x\le\max(0,b-K)<2j,\qquad
             J>h_x,\qquad
 \min(I,\lfloor(I+j+1)/2\rfloor)>h_x/2.}
\end{equation*}
Indeed \(I\le K-j\), so \(J\ge b+1-K\), and the two grades in
the minimum are at least \(j\). Thus on grade \(I\) both the norm
and trace increments are ordinary for the scalar. On grade \(J\)
the norm term is killed and the line \(\xi\) is ordinary. Translation
by this last unit subgroup in both Tate integrals restricts to the
residual grade \(I=m+1-J\). This gives \eqref{calc:105g}, with identical shell
normalizations. For integral \(x\) the assertion follows directly
by triviality on positive increments. The calculation also shows
that \(R_x=R_{x'}\) if \(v_F(x-x')+I>0\).

Here is the arithmetic identity that will replace a common compact
field at this conductor:
\begin{equation}\label{calc:105h}
\fitmath{.86\linewidth}{{\displaystyle
 \frac{\lambda_{E/F}K_E(\Phi,z+c)}{C_\chi}
    =\mu_D(z^2 U_A)\,\kappa(N_Dz)\,\kappa(\ell_A)\,R_{x_A}.}}
\end{equation}
For the coefficient bound in \eqref{calc:105f}, reducing \(Z(c_i)\) in
\(1,c_i\) gives a coefficient of \(c_i\) of order at least \(k\),
and its constant term is a principal unit. In the basis \(1,c_i^{-1}\)
this gives \(\ell_i\) a principal unit and \(v_F x_i\ge K-b\).
The polynomial bounds are detailed below.

To prove \eqref{calc:105h}, raise the source and the possible scalar by \eqref{calc:102e}.
For the arithmetic line of \(H\) prescribe instead
\begin{equation}\label{calc:105i}
\fitmath{.86\linewidth}{\xi^+(1+\pi v)=\xi(1+v)
    \psi_H((\pi^{-1}-1)cv),\qquad v_H v\ge I,\qquad c^+=\pi^{-2}c .}
\end{equation}
Its multiplicativity follows by the proof of \eqref{calc:102e} with the true
ordinary grade \(\lfloor m/2\rfloor+1\), since \(2I\) reaches this
grade and \(3I>m\). Extend the character arbitrarily. Its true
ordinary law holds at \(c^+\) on grade
\(\lfloor m/2\rfloor+3\); it has Swan \(m+4\). Therefore the induction
has odd Swan \(b+4>2j\) and is irreducible, since a reducible quadratic
induction of Swan \(>2j\) has even Swan. We are transporting only the
arithmetic line of the smaller core. There is no assumption that its
old compact field or its old correcting character transports.

The joint \(K_E\) in \eqref{calc:105h} is unchanged. For detail, the proof of
\eqref{calc:102f}--\eqref{calc:102m} with target depth \(t=k\) uses \(k>3w/2\) if
\(j\le w/2\), and the earlier grade \eqref{calc:102h} with \(k>2j\) otherwise.
Both bounds hold here. On the residual support of order
\(\ell>k/4,\ \ell+d_E\ge k/2\), the trace to \(H\) has \(H\)-grade
at least \(K-j\) by \eqref{calc:102i}, and all higher terms have grade \(>k\).
Thus both norm increments in \eqref{calc:102k} reach the grade \(I\) of \eqref{calc:105i}.
Their difference has \(H\)-grade \(>k>b/2\) and is ordinary.
All other estimates there continue to hold since \(b/2<k\).
The possible \(K_F(\chi,q)\) is unchanged by \eqref{calc:102m} as well.

Under a step \(k\mapsto k+2,\ b\mapsto b+4\), the grades \(I,J\)
increase by two. The substitutions \(v\mapsto\pi v\) and
\(x\mapsto\pi^{-2}x\) preserve both phases of \eqref{calc:105g} exactly, since
\(N_{H/F}\pi=\pi^2\). The scalar cutoff inequalities persist under
iteration. In particular \(I\) and \(J\) grow by two, the trace bound
\(\lfloor(I+j+1)/2\rfloor\) grows by one and the scalar height grows
by at most two. This proves invariance of \(R_x\), even if \(x\) was
originally integral. The other factors in \eqref{calc:105h} are fixed because
\(U_A,Z(c),\ell_A\) are unchanged, \(x_A\) scales by \(\pi^{-2}\),
and the two ground powers in \(z^2,N_Dz\) are squares. The source correction is unchanged by the quartic
transport following \eqref{calc:102e}. Indeed
\(L_D=(s+1)/2-w\ge2w+1\), so that correction is trivial
on the source increments at both levels. This step does not
use a compact realization of the old quadratic coefficient.

After sufficiently many steps the inducing Swan is at least \(4j+1\).
The arithmetic coefficient can now be used for the compact
field by the rank-two simple-character result recalled before \eqref{calc:18}.
At these raised conductors the first assertion of
Proposition~\ref{calcs:D1.50} gives equality of the two full
roots. Indeed the new \(s+8r,b+4r\) after \(r\) steps satisfy
\eqref{calc:102b}. Thus \eqref{calc:105d}--\eqref{calc:105e}
over this common field identify their normalized ratio
with
\(\mu_D(z^2U_A)\mu_H((N_Dz)Z(c))\).
The standard rank-two comparison for the lower scalar coefficient
\(x_A\) gives
\(\mu_H(1+x_A/c)=R_{x_A}\), since \(v_Fx_A\ge K-b>-b/2\) at every
step. Also \(\mu_H|_{F^\times}=\kappa\). This proves \eqref{calc:105h} at the
raised level, and the preceding exact transports prove it at the
original level.

\proofstep{2}{Comparison over the compact defining field}\hypertarget{proofstep:3592016}{} 

Put \(Q_0=\lfloor b/4\rfloor\), write \(\Delta\) for compact minus
arithmetic, and \(p=p_A,\ n=n_A\). The ordinary labels and the
standard scalar comparisons give
\begin{equation}\label{calc:105j}
\fitmath{.86\linewidth}{v_F\Delta p\ge-j,\qquad v_Fp_i\ge(j-b)/2,\qquad
                 n_N/n_A\in U_F^{Q_0+1}.}
\end{equation}
Indeed on \(U_F^{j+1}\) both field labels are ordinary and their
central restrictions differ by \(\kappa\), trivial there. The trace
ideal gives the bound on \(p_A\), and \(b\ge3j\) gives it on \(p_N\).
For scalars of height at most \(Q_0\) the determinant twist is trivial
on the compact period-two ordinary subgroup of grade \((b+1)/2\):
the trace has ground grade at least \(\lceil (b+1)/4\rceil>Q_0\)
and the quadratic term is deeper. On the arithmetic Tate middle
subgroup of grade \(\lceil m/2\rceil\) both the trace and norm
increments have grade at least \(j>Q_0\). Thus the two standard
scalar quotients read the inverse scalar values at \(n_N,n_A\).
Testing all such characters gives the norm congruence, using tame
characters when \(Q_0=0\).

Insert \eqref{calc:105h} in \eqref{calc:105e}. The central identity
\(\lambda_N|_{F^\times}=\kappa\,\xi|_{F^\times}\) reduces the
arithmetic endpoint to
\(E_A=\xi(Z(c))\kappa(\ell_A)/R_{x_A}.\)
Consequently the required comparison is
\begin{equation}\label{calc:105k}
\fitmath{.86\linewidth}{\psi_F(4\Delta p)=\Gamma(U_N/U_A)\,
                         \lambda_N(Z(c_N))/E_A .}
\end{equation}
We give the differential calculation to include the case \(b=3j\)
and the scalar-leading \(z\) in the same argument.

Fix a conjugate \(a\) of \(B\), and put
\begin{equation*}
\fitmath{.987\linewidth}{\rho=k-j,\quad \delta=k-b/2,\quad
 P_i=ap_i,\quad N_i=a^2n_i,\quad d=ac,\quad
 v_i=-a x_i/N_i .}
\end{equation*}
Then \(v_F P_i\ge\delta+j/2,\ v_F N_i=2\delta,\ v_F d=\delta\).
Reduce the integral polynomial
\(\prod_m(1+(B_m/a)X)\) modulo \(X^2-P_iX+N_i\), where \(B_m\)
are the four conjugates. If its reduction is \(A_i+C_i X\), then
\(\ell_i=A_i+P_iC_i,\ \ell_i v_i=C_i\), since
\(1/c_i=(p_i-c_i)/n_i\). In particular \(\ell_i\) is a principal
unit, \(v_i\) is integral, and \(x_i=-a n_i v_i\) has order
at least \(K-b\). These identities hold also for a repeated
conjugate. The coefficients of \(\ell_i,C_i\) are integral polynomials
in \(P_i,N_i\) and the inverses of \(\ell_i\) have unit denominators.

By \eqref{calc:105j},
\begin{equation*}
\fitmath{.987\linewidth}{v_F\Delta P\ge\rho,\qquad
 v_F\Delta N\ge2\delta+Q_0+1\ge\rho,\qquad \rho>j .}
\end{equation*}
For the middle inequality use \(k>2j,\ b<4j,\ Q_0+1>b/4\).
It follows that \(\Delta\ell,\Delta v,\Delta(Nv)\) all have order
at least \(\rho\). Hence \(v_F(x_N-x_A)\ge-j\).
If \(I>j\) then \eqref{calc:105g} gives \(R_{x_N}=R_{x_A}\).
If \(b=3j\), both coefficients have order at least \(1-j\), giving
the same conclusion even at \(I=j\).

We apply the rank-two scalar comparison at \(x=x_N\), with
\(\eta=\eta_x\). Its compact coefficient is \(c_N+x\), by the determinant
expansion on the period-two ordinary subgroup since \(h_x<b/2\).
On the arithmetic field use \eqref{calc:105f}. Cancelling the common additive
phase and applying the central restriction gives exactly
\begin{equation}\label{calc:105l}
\fitmath{.86\linewidth}{\frac{\lambda_N(Z(c_N))}{E_A}
  =\kappa(\ell_N/\ell_A)
   \,\xi\!\left(\frac{\ell_N(1+x_N/c)}{Z(c)}\right)
   \eta\!\left(\frac{n_A+xp_A+x^2}{n_N+xp_N+x^2}\right).}
\end{equation}
The first factor is one by the bound on \(\Delta\ell\).
For the other factors in \eqref{calc:105k}--\eqref{calc:105l}, the quartic increment has
order at least \(\rho>k/2\). The \(\xi\)-increment has order at least
\(\min(\rho,\delta+Q_0+1)>(b-j)/4.\)
Indeed in the term \(\Delta(N\ell v)/d\), a varied \(N\) has order
at least \(2\delta+Q_0+1\), and a varied \(\ell v\) occurs with a
factor \(N\) of order \(2\delta\). This sharper estimate works also
at \(b=3j\). The \(\eta\)-increment has order at least
\(\min(Q_0+1,\rho)>h_x/2\), by \(v_Fx\ge K-b\). Thus all three
characters are evaluated on their genuine ordinary groups.

The quartic exponent is exactly
\(\Tr_{D/F}[(\Delta p+B\Delta n)/U_A]\).
The \(\xi\)-exponent before trace is
\begin{equation*}
\fitmath{.987\linewidth}{a^{-1}\frac{d\Delta\ell-\Delta(N\ell v)}{Z(c)}.}
\end{equation*}
The scalar exponent is
\begin{equation*}
\fitmath{.987\linewidth}{a^{-1}\frac{v_N(\Delta N-N_Nv_N\Delta P)}
                         {1-P_Nv_N+N_Nv_N^2}.}
\end{equation*}
In these expressions every scaled denominator is a unit. Expanding
in the two increments \(\Delta P,\Delta N\) about \(P_A,N_A\), the
terms of degree at least two have order at least
\(2\rho-k=k-2j>0\). These bounds in the splitting field apply to
all conjugates, so only the first differentials remain in the
ground additive character.

To evaluate these differentials let
\(\epsilon=(c\Delta p-\Delta n)/(c-\bar c)\).
Then \(\epsilon+\bar\epsilon=\Delta p\) and
\(\bar c\epsilon+c\bar\epsilon=\Delta n\).
Differentiating \(Z(c)=\ell(1+x/c)\) and then keeping the denominator
\(c\) fixed in the varied endpoint gives the \(\xi\)-exponent to
first order as
\begin{equation*}
\fitmath{.987\linewidth}{\Tr_{H/F}
   \left[\left(cZ'(c)/Z(c)+x_A/(c+x_A)\right)\epsilon\right].}
\end{equation*}
The trace of its second summand is
\(x_A(\Delta n+x_A\Delta p)/N(c+x_A)\), which cancels the scalar
exponent to first order. For each conjugate \(B_m\) the quartic
summand equals the trace in \(c,\bar c\) of
\(\epsilon/(1+cB_m)\), by the two identities for \(\epsilon\).
The corresponding term of \(cZ'(c)/Z(c)\) completes that trace to
\(\Delta p\). Summing over the four conjugates gives \(4\Delta p\).
This is \eqref{calc:105k}, proving the signed comparison. The denominator
\(c-\bar c\) is used only in the exact algebraic evaluation of the
differential, after controlling the full nonlinear error in integral
coordinates.

\proofstep{3}{The scalar boundary \(h=2j>s/4\)}\hypertarget{proofstep:3597993}{} Consider the scalar boundary \(h=2j>s/4\).  The same conclusion holds
at this endpoint. Here \(w<4j/3,\ j>w/2\) and the improved joint
cutoff \eqref{calc:102h} gives residual grade \(4j\), of normalized order
\(\ell=j/2=k/4\). The proof of the ordinary law on the earlier joint
subgroup still applies since \(k>3w/2\). In transporting the joint
phase only the ground input reaches depth \(k\). For either of the
strictly shallower inputs \(D,H\), the quadratic norm term has order
at least \(2\ell=j\), strictly above half the input depth. The cubic
term has order at least \(3\ell+d_E-d_K=2j+w/8-d_K\) for each input
\(K=D,H,F\), and the fourth and product errors for \(D,H\) reach
order \(2j-d_K\), sufficient by strict separation.

For the ground input the second coefficient has order at least
\(2\ell+\min(w,j_D)/4>j\) by the tower expansion in \eqref{calc:102h}. The
trace has order at least \(j+w/8\), so the product error has order
\(>2j\). The fourth coefficient also has order \(>2j\). Indeed at
equality in the input order all eight conjugates have the same
leading term, and \(\binom84\) is even. Wild inertia is transitive
on these embeddings: inertia is transitive by total ramification,
and its wild subgroup is normal of odd index, so the number of
wild orbits divides both that index and eight. Each wild automorphism
acts trivially on the leading term. The same observation in degree
four, with \(\binom42\) even, shows that \(\Gamma\) is ordinary on
increments of order \(\ge j\): their trace has order \(>j\), their
second coefficient has order \(>2j\), and the original source is
strictly shallower. This verifies the normalized transport at the
boundary. The subsequent steps keep \(k>2j\).

For the scalar quotient \(I=j,\ J=b-2j+1\), and the ordinary and
cubic inequalities hold since \(b<4j\). In the differential proof
\(\rho=j,\ \delta>0\), but \(v_F\Delta N\ge4j-b+\lfloor b/4\rfloor+1>j\).
For the last grade write
\(\prod_m(1+(B_m/a)X)=1+\sum_{i=1}^4 F_iX^i\).
The integral reduction modulo \(X^2-PX+N\) used above gives
\[
 \ell=1+F_1P+F_2(P^2-N)+F_3(P^3-2PN)
                    +F_4(P^4-3P^2N+N^2).
\]
Here \(F_1=\Tr_D(B)/a\) has positive order by the trace
ideal. Both \(P_i,N_i\) have positive order, so
\(v_F\Delta\ell>j\). Since \(v_i\) is integral with
\(v_F\Delta v\ge j\), the differences \(\Delta(Nv)\) and
\(\Delta(N\ell v)\) also have order \(>j\). Now
\(x_i=-N_i v_i/a\) and \(v_F a=2j\), whence
\(v_F\Delta x>-j\). This strict inequality gives identical
arithmetic scalar quotients on the actual grade \(I=j\).
The quartic increment of order at least \(j\) is ordinary as just
proved. In the two remaining exponents the basic quadratic
error bound after division by \(a\) is now \(2\rho-k=0\).
Only a term in \((\Delta P)^2\) could survive, since
\(v_F\Delta N>j\). Its coefficient before division by \(a\)
has positive order. In the \(\xi\)-exponent it contains \(d\)
or \(N_A\). In the scalar exponent set \(\Delta N=0\) to
read off the pure \(\Delta P\) terms. The numerator then
contains \(N_A\Delta P\), and the other factors have integral
expansions with unit denominators. Thus the same first
differential proves \eqref{calc:105k}. In particular the phase
\(\psi_F(4\Delta p)\) is retained on both sides. The bound
\(v_F(4\Delta p)\ge2e-j\) alone would not discard it at
\(j=2e\).

\proofstep{4}{Exhaustion of signed scalar and quadratic tests}\hypertarget{proofstep:3600669}{}  For every odd \(s>6w,\ s>16e\), all rank-one and rank-two tests now match. Indeed Proposition~\ref{calcs:D1.52} handles every primitive quadratic core. A ramified induced minimal core has a least-break presentation with \(b\ge3j\). We use \eqref{calc:102b} if \(b\ge4j+1\), and \eqref{calc:105a} otherwise since \(s/4>4e\ge2j\). The case \(h=2j>s/4\) just proved will also be used at the smaller depths. The inverse at fixed coefficient is that of
Proposition~\ref{calcs:D1.55}.
\end{proof}

\begin{proposition}[The lower comparison through the common residual phase]\label{calcs:D1.54}
For a quartic defining field without a quadratic intermediate field, odd \(s>6w\), and an induced quadratic core with \(3j\le b\le4j-1\), the lower-core comparison holds when \(s\ge b+4j\). Together with the other tests this gives all signed comparisons and
the fixed-coefficient inverse for this defining-field family when
\(s\ge16e-1\).
\end{proposition}
\begin{proof}
Assume \(D/F\) is a totally ramified quartic without a quadratic intermediate field, \(s>6w\) is odd, and the ramified quadratic core has odd Swan \(3j\le b\le4j-1\). Retain the genuine, possibly different fields \(H_A,H_N\) and ordinary data \(c_i,p_i,n_i,\ell_i,z_i,x_i\) of Proposition~\ref{calcs:D1.51}. Take \(k=s/4,\ B=\beta^{-1},\ K=\lceil k\rceil,\ Z(X)=N_D(1+BX)\) and \(U_i=1+p_iB+n_iB^2\). The bound
\(s\ge b+4j\) gives \(g=s-2b\ge4j-b>0\). We verify the arithmetic
step needed for the differential argument over the two fields
with arbitrary \(w\). All grades below are integral on the
indicated fields.

For \(g>2j\) use \eqref{calc:103a}; for \(s>8j\) use \eqref{calc:105a}. The following argument is needed only for \(b+4j\le s<8j\).

Now take \(g\le2j\). Then \(7j\le s<10j\), \(w<s/6<2j\), and \(j_D=4j-w,\ W=w+4j,\ w_{E/H_A}=w\). Put \(H=H_A,\ c=c_A\), and use
\begin{equation}\label{calc:106b}
\fitmath{.86\linewidth}{L=s-4j,\quad J_0=s+1-w,\quad
 m=(s+1)/2,\quad I=\min(K-j,\lceil(b-j)/2\rceil),\quad J=b-j+1-I.}
\end{equation}
Here \(L\ge b\), \(3I>b-j\) and \(2I\ge\lfloor(b-j)/2\rfloor+1\), since \(3(K-j)>b-j\) by \(s\ge b+4j,\ b<4j\).

For \(D\) use the refinement \(Q_D(y)=\psi_D(\beta y)/\theta(1+y)\) on grade \(l=\min(L,m-w)\). For \(H\) use \(Q_H(y)=\psi_H(cy)/\xi(1+y)\) on grade \(I\). Both are genuine quadratic refinements with the respective raw polar coefficients. For the first, \(2l\ge m,\ 3l\ge s+1-w\) follow from \(s>6w,\ L\ge3j,\ s\ge7j\); for the second use the two inequalities just noted. The ordinary law for \(\xi\) has threshold \(\lfloor(b-j)/2\rfloor+1\). Indeed \(Q(x+y)/(Q(x)Q(y))\) is the character of \(1+xy/(1+x+y)\), hence exactly \(\psi(a xy)\) for the respective coefficient \(a\): the quadratic increment is ordinary and the cubic error is in the raw additive kernel.

Let \(\lambda=\pi_F^d\) for an arbitrarily large integer \(d\). Pass to the coefficients \(\beta^+=\lambda^{-2}\beta,\ c^+=\lambda^{-2}c\), prescribing
\begin{equation}\label{calc:106c}
\fitmath{.86\linewidth}{Q_D^+(\lambda y)=Q_D(y),\qquad
                 Q_H^+(\lambda y)=Q_H(y)}
\end{equation}
on the indicated grades. These are the prescriptions \eqref{calc:23} in the increasing direction, multiplicative by the preceding quadratic bounds. For the source apply this first to the compact label. The old correction is trivial starting at \(l\), since \(l\ge\lceil4w/3\rceil\). The scalar translation theorem for Swan conductors eight apart gives exactly the same correcting character \(\mu_D=\theta/\Lambda\) after scaling. Indeed \eqref{calc:106c} includes the original threshold \(m-w\), and iteration uses that same threshold shifted by four at each step. On the test prescribe the arithmetic character first. Its ordinary law gives the genuine high quadratic pair with common coefficient \(c^+\) as in \eqref{calc:18}, using \(b+4d\ge4j+1\). The induced line pair is irreducible by odd Swan above \(2j\).

\proofstep{1}{Joint quotient with a nonordinary quadratic norm}\hypertarget{proofstep:3604673}{} 

Both \(\theta_E\) and \(\theta_E\xi_E\) are ordinary at the displayed raw coefficients on grade \(J_0\). For the source use \(\lceil(J_0+j_D)/2\rceil\ge m\) and \(J_0>s-w\); for the test use \(J_0\ge2(b-j)+1\). Hence both normalized Tate integrals in their ratio can be restricted to \(1+x,\ v_E x\ge L=2s+1-W-J_0\). At the high scale both cutoffs increase by \(8d\); use the variable \(\lambda x\).

The test integrand on this support agrees exactly at the two scales. Indeed for \(S_i=e_{i,E/H}(x)\),
\begin{equation*}
\fitmath{.987\linewidth}{v_H S_1\ge\lceil(L+w)/4\rceil\ge I,\qquad
  v_H S_2\ge\lceil L/2\rceil,\qquad
  v_H S_i>b-j\quad(i\ge3).}
\end{equation*}
The last bound uses \(L\ge b,\ b<4j\). The denominator error \(S_1S_2\) also has grade \(>b-j\) by the same degree bound. Thus at both scales the normalized test phase is \(Q_H(S_1)\psi_H(-cS_2)\).

Write \(A=\Tr_{E/D}x,\ T=N_{E/D}x\). Then \(v_D A\ge\lceil(s-w)/2\rceil\ge m-w\), \(v_D T\ge L\). By \eqref{calc:106c} the normalized high source phase on the scaled variable is
\(P(x)=Q_D(A)\psi_D(-\beta T).\)
In fact the scaled quadratic norm \(\lambda^2T\) is ordinary and its denominator error vanishes for large \(d\). The original source phase is exactly \(P(x)R(x)\), where
\begin{equation}\label{calc:106d}
\fitmath{.86\linewidth}{R(x)=Q_D(T)\psi_D(\beta AT).}
\end{equation}
This follows by using the polar law on \(A+T\). For \(s>8j\), \(L\ge m\) and \(R=1\). For \(s<8j\), put \(r=8j-s\); thus \(1\le r\le j,\ g\ge r\). Here \(R\) is constant modulo \(\pp_E^{4j}\). For an increment \(y\) of this grade,
\begin{equation*}
\fitmath{.987\linewidth}{v_D(\Delta T)\ge\min(4j,\lceil(L+4j+j_D)/2\rceil)=4j,\qquad
 v_D(\Delta A)\ge4j-\lfloor w/2\rfloor .}
\end{equation*}
In particular \(4j\ge m\); the products \(T\Delta T,\ A\Delta T,\ \Delta A\,T,\ \Delta A\,\Delta T\) all have grade at least \(s+1-w\), proving the assertion by \eqref{calc:106d}.

To see that this same value cancels in the two integrals, set
\begin{equation*}
\fitmath{.987\linewidth}{J'=\max\!\left(\left\lceil\frac{2s+1-W}{2}\right\rceil,\ 2(b-j)+1\right),
 \qquad K'=2s+1-W-J'.}
\end{equation*}
We have \(4j\le K'\le J'\le J_0\): for the first entry in the maximum use \(s\ge7j,\ w<2j\), and for the second use \(s+g\ge8j,\ w<2j\). The polar of the high phase \(P\) is \(\psi_E(\beta xy)\).
Indeed, with trace and conjugation over \(D\),
\[
 (\Tr x)(\Tr y)-\Tr(x\bar y)=\Tr(xy).
\]
Thus \(P\) restricts to an additive character on \(\pp_E^{J'}\). Write that restriction as \(\psi_E(-u y)\). The test phase is one there and has polar character \(\psi_E(cxy)\) on the entire support. Translating either integral by \(y\in\pp_E^{J'}\) therefore restricts the source and joint variables to
\begin{equation}\label{calc:106e}
\fitmath{.86\linewidth}{\frac{u}{\beta}+\pp_E^{K'},\qquad
           \frac{u}{\beta+c}+\pp_E^{K'},}
\end{equation}
respectively. The same holds with the low factor \(R\), by its invariance. The centres belong to \(\pp_E^L\), since \(P\) is one on \(\pp_E^{J_0}\). They agree modulo \(\pp_E^{4j}\), because \(v_E(c/\beta)=2g\) and \(L+2g\ge4j\). Thus one common value of \(R\) multiplies the two low integrals. With \(K_M\) as in \eqref{calc:24}, the normalized ratio
\begin{equation*}
\fitmath{.987\linewidth}{\frac{K_E(\theta_E\xi_E,\beta+c)}
                 {K_E(\theta_E,\beta)}}
\end{equation*}
is exactly its high counterpart, including the sign. As throughout, the variable changes and shell normalizations contribute positive real factors and the normalized factors have modulus one.

\proofstep{2}{Descent of the effective quadratic endpoint}\hypertarget{proofstep:3608331}{} 

Write \(\kappa=\kappa_{H/F}\). The proved high comparison and the source reference at \(\kappa\) show that the last ratio equals
\begin{equation}\label{calc:106f}
\fitmath{.86\linewidth}{\mu_D(U_A)\,\mu_H^+(Z(c)).}
\end{equation}
Indeed the high standard quotient at \(\kappa\) is \(\kappa(N_D\beta^+)^{-1}\), cancelling the corresponding central restriction. The two relative norm arguments are unchanged by common scaling. Equivalently divide the joint equality \eqref{calc:25} by the identity at \(\theta_E^+\) obtained by induction from \(Y^+(1+\kappa)\).

For \(x=x_A\) or \(x_N\), choose a scalar \(\eta_x\) with ordinary coefficient \(x\) when its height is positive, using the trivial scalar when integral. Let
\begin{equation*}
\fitmath{.987\linewidth}{C_x=\frac{K_H(\xi(\eta_x\circ N_H),c+x)}{K_H(\xi,c)}.}
\end{equation*}
The heights are at most \(\max(0,b-K)\), so \(2I>h_x,\ I+j>h_x,\ J>h_x\) by \eqref{calc:106b} and \(2K>b\). On grade \(I\) the scalar norm pullback has normalized phase \(\psi_F(-xN_H y)\), since both the norm and trace increments are in the scalar ordinary group. At the high scale choose a scalar of coefficient \(\lambda^{-2}x\) when \(x\ne0\). Its phase on \(\lambda y\) is the same by the identical degree bounds. On grade \(J\) the scalar norm phase is one and \(\xi\) is ordinary. Thus \(C_x\) is the ratio of phases of the sums of \(Q_H(y)\psi_F(-xN_Hy)\) and \(Q_H(y)\) over grades \(I\) through \(J-1\), unchanged by \eqref{calc:106c}. The high scalar law \eqref{calc:34}, applied relatively to \(c^+\), gives
\begin{equation}\label{calc:106g}
\fitmath{.86\linewidth}{\mu_H^+(Z(c))=\kappa(\ell_A)\,C_{x_A}.}
\end{equation}
Here \(\ell_A\) is unchanged, whereas \(x_A\) scales by \(\lambda^{-2}\). We use the endpoint notation of Lemma~\ref{calcs:D1.53}.
For \(k<2j\) the two cosets in \eqref{calc:106e} have the same image
modulo \(\pp_E^{4j}\), so the factor \(R\) cancels in the quotient.
Equations \eqref{calc:106f} and \eqref{calc:106g} therefore give
the effective arithmetic endpoint directly on these grades,
\begin{equation}\label{calc:106h}
\fitmath{.86\linewidth}{E_A=\xi(Z(c_A))\,\kappa(\ell_A)/C_{x_A}.}
\end{equation}
The quartic label at \(U_A\) is now \(\Lambda\), since the factor \(\mu_D(U_A)\) in \eqref{calc:106f} cancels \(\theta/\Lambda\) there. No assumption about a low common inducing field was needed.

At the original conductor one must distinguish the two references.
Expanding the unnormalized factors in the ratio above gives
\[
 \frac{w(YT_0)}{w(Y)w(Y\kappa)}
  =\frac{\psi_F(4p_A)}
     {\Lambda(U_A)\,\xi(N_D\beta)\,E_A}.
\]
The compact quotient in \eqref{calc:103d} has denominator
\(w(\Pi)^2\) as reference. To give it the same reference,
multiply it by
\[
 \frac{w(Y)}{w(Y\kappa)}
  =\Lambda(1+\alpha B)\,\kappa(N_D\beta)\,
      \kappa(Z(\alpha))\psi_F(-4\alpha),
\]
where \(\alpha\) is an ordinary coefficient of \(\kappa\).
This is the lower scalar formula on the period-four chain,
valid since \(j<k\). The central restriction of \(\lambda_N\)
then cancels the factor \(\kappa(N_D\beta)\). This gives precisely
\eqref{calc:106k} below with \(S=s,\ \Gamma=\Lambda\).
We prove the resulting identity for both shapes together.

\proofstep{3}{Dominating scalar and the integral boundary}\hypertarget{proofstep:3612012}{} 

Keep \(s>6w\), \(3j\le b\le4j-1\). Suppose the scalar \(\chi\) has height \(h>s/4\) and
\(b+4j\le S=4h\le8j.\)
Then \(h>b/2,\ h>j\), and the same comparison holds for \(\chi T_0\). Write \(q_\chi\) for its ordinary coefficient and put
\begin{equation*}
\fitmath{.987\linewidth}{z=\beta+q_\chi,\quad B=z^{-1},\quad
 \nu=\theta(\chi\circ N_D),\quad \Gamma=\Lambda(\chi\circ N_D),
 \quad g=S-2b,\quad r=8j-S.}
\end{equation*}
We use \(B\) in the definitions of \(U_i,Z,\ell_i,x_i\). We have \(0\le r\le j,\ g\ge r,\ g>0,\ w<S/6<2j\). The breaks are again \(j_D=4j-w,\ W=w+4j\). In \eqref{calc:106b}--\eqref{calc:106e} replace \(s,\beta,\theta\) by \(S,z,\nu\) and take
\begin{equation*}
\fitmath{.86\linewidth}{m=2h,\quad L=S-4j,\quad J_0=S+1-w,\quad
 l=\min(L,m-w),\qquad I=h-j,\quad J=b+1-h.}
\end{equation*}
The input \(\nu\) is ordinary at \(z\) on grade \(m\). Indeed \(\theta\) is ordinary there. In the ground norm of \(1+y\) for \(v_Dy\ge2h\), the trace has grade \(>h/2\) by the different, and the degree-two term has grade \(>h\) since the four conjugates agree to leading order and \(\binom42\) is even. All higher terms have grade \(>h\). The same argument works for \(\Gamma\).

The high comparison requires a \emph{coherent} lift of both \(\theta\) and \(\chi\). We give the details. One has
\(3l>S,\qquad l\ge\lceil4w/3\rceil .\)
For \(L\) use \(S\ge7j\), and for \(m-w\) use \(S>6w\). In particular \(2l\ge m\). Apply \eqref{calc:106c} to the original quartic compact label, with coefficient \(\beta\), on grade
\(\min(l,(s+1)/2-w)\). The two quadratic bounds hold there and the correction is trivial on this group. As before the arithmetic label is lifted with the same \(\mu_D\). On \(F\) lift \(\chi\) by \eqref{calc:106c} on grade
\begin{equation*}
\fitmath{.987\linewidth}{i_\chi=\min(\lceil h/2\rceil,\lceil(l+w)/4\rceil)
          =\min(\lceil h/2\rceil,h-j+\lceil w/4\rceil).}
\end{equation*}
Here \(3i_\chi>h,\ 2i_\chi\ge\lfloor h/2\rfloor+1\) since \(h\ge7j/4\). For \(v_D y\ge l\), the trace to \(F\) reaches \(i_\chi\), every higher norm term is in the ordinary range of \(\chi\) because \(l>h\), and all terms of degree at least three are beyond its Swan because \(3l>4h\). This includes the degree-three denominator error. Thus
\begin{equation*}
\fitmath{.987\linewidth}{Q_{\chi\circ N_D}(y)
   =Q_\chi(\Tr_D y)\,\psi_F(-q_\chi e_{2,D/F}(y)).}
\end{equation*}
Both factors agree at the two scales with \(y\) replaced by \(\lambda y\). Consequently the genuine \(\nu^+=\theta^+(\chi^+\circ N_D)\) realizes \(Q_{\nu^+}(\lambda y)=Q_\nu(y)\) for the whole required grade \(l\). The arithmetic line on \(H\) is lifted as before on grade \(I\), since \(3I>b-j\) and \(2I\ge\lfloor(b-j)/2\rfloor+1\). This proves the required version of \eqref{calc:106c}.

The argument \eqref{calc:106d}--\eqref{calc:106e} now holds with \(S,z,\nu\). To check the even endpoint, \(v_D A\ge\lceil(S-w)/2\rceil=m-\lfloor w/2\rfloor\), so \(v_D(A\Delta T)\ge S+1-w\) even when \(r=0\). The other cross bounds are \(v_D(T\Delta T)\ge S\) and \(v_D(T\Delta A)\ge S-\lfloor w/2\rfloor\). For \eqref{calc:106e} use \(S\ge7j,\ S+g\ge8j\). Hence the normalized joint-to-source ratio is the same at the two scales. At the high scale the scalar-leading theorem applies to the lifted pair. The compact expression relative to the squared standard factor of the lifted quartic twist has the same form as the ordinary lower quotient, by \eqref{calc:105d} or the standard formulas below. The high \(\kappa\) reference is again the pure norm value. Thus \eqref{calc:106f}--\eqref{calc:106h} remain valid, with \(\mu_D=\nu/\Gamma\). In particular
\begin{equation}\label{calc:106j}
\fitmath{.86\linewidth}{\frac{w(Y\chi T_0)}{w(Y\chi)w(Y\chi\kappa)}
 =\psi_F(4p_A)\Gamma(U_A)^{-1}\xi(N_Dz)^{-1}E_A^{-1}.}
\end{equation}
For precision on the compact reference, the upper scalar formula gives
\(w(\Pi\chi)=K_F(\chi,q_\chi)^4\psi_D(z)\Gamma(z)^{-1}\).
The upper resultant, using the compact quadratic standard factor, gives
\begin{equation*}
\fitmath{.987\linewidth}{\frac{w(\Pi\times\chi\tau_0)}{w(\Pi\chi)^2}
 =\psi_F(4p_N)\Gamma(U_N)^{-1}
   \lambda_N((N_D z)Z(c_N))^{-1}.}
\end{equation*}
Indeed the two copies of the fourth power of \(K_F\) cancel the eighth power in \eqref{calc:105d}. Choose an ordinary coefficient \(\alpha\) of \(\kappa\) of valuation \(-j\). On grade \(\lceil h/2\rceil\) the character \(\kappa\) is ordinary at \(\alpha\), since \(h>j\). Thus the one-variable Tate shell gives \(K_F(\chi\kappa,q_\chi+\alpha)=K_F(\chi,q_\chi)\). The upper source standard formula at these two scalars and signed scalar matching give
\begin{equation*}
\fitmath{.987\linewidth}{\frac{w(Y\chi)}{w(Y\chi\kappa)}
 =\Gamma(1+\alpha B)\kappa(N_Dz)\kappa(Z(\alpha))\psi_F(-4\alpha).}
\end{equation*}
Combining with \eqref{calc:106j}, using \(\lambda_N|_{F^\times}=\kappa\,\xi|_{F^\times}\), leaves exactly
\begin{equation}\label{calc:106k}
\fitmath{.86\linewidth}{\psi_F(4(\Delta p-\alpha))
 =\Gamma\!\left(\frac{U_N/U_A}{1+\alpha B}\right)
   \kappa(Z(\alpha))\,\frac{\lambda_N(Z(c_N))}{E_A}.}
\end{equation}
Here are the differential bounds to include \(S=8j\). We retain the notation of \eqref{calc:105j}--\eqref{calc:105l}, with
\begin{equation*}
\fitmath{.987\linewidth}{k=h,\quad Q_0=\lfloor b/4\rfloor,\quad \rho=h-j,\quad
  \delta=h-b/2,\quad \sigma_0=2h+Q_0+1-b .}
\end{equation*}
The central restrictions on \(U_F^{Q_0+1}\) give \(v_F(\Delta p-\alpha)\ge-Q_0\). We have
\begin{equation*}
\fitmath{.987\linewidth}{\rho=j-r/4,\quad \delta\ge r/4,\quad\delta>0,\quad
 \sigma_0>j+r/4,\quad h-Q_0>j,\quad2\rho>j .}
\end{equation*}
In normalized conjugate coordinates \(P_i=ap_i,\ N_i=a^2n_i\) the varied terms have orders \(\ge\rho,\ge\sigma_0\) respectively. A varied \(P\) with an additional \(P\) or \(N\) has order \(>j\), since the two added orders are \(\ge\delta+j/2,2\delta\). Therefore \(U_N/U_A-1-\alpha B\) has order \(>j\), and \(\ell_N/(\ell_A Z(\alpha))\in U_F^{j+1}\) by the linear term \(\Delta p\,\Tr_D B\) in \(\Delta\ell\). For both estimates put \(k=S/4\), taking \(S=s\) in the odd case.
Here \(4\delta=g\ge r\) and \(I=\lceil k\rceil-j\) since
\(k\le2j,\ b\ge3j\). Hence
\[
 \fitmath{.987\linewidth}{v_F(x_N-x_A)+I\ge\min(\sigma_0,2\delta+\rho)-k+I
 \ge\min(\sigma_0-j,2\delta-r/4)>0 .}
\]
Thus the two middle phases agree, and the corrected quartic unit is ordinary since \(j\ge h/2\). Its exponent is \(\Tr_D((\Delta p+B\Delta n)/U_A)-4\alpha\) modulo the ground additive kernel, since the additional error has order \(>j-j=0\).

As in \eqref{calc:105l}, the \(\xi\)- and scalar increments have orders at least \(\min(\rho,\delta+Q_0+1)>(b-j)/4\) and \(\min(Q_0+1,\rho)>h_x/2\) respectively. The nonlinear errors containing a varied \(N\) or a base \(N\) have orders at least \(\sigma_0+\rho-h>0\) or \(2\delta+2\rho-h=2\delta-r/4>0\). Let \(L_{pp}\) be the part of \(\Delta\ell\) of degree at least two
in \(\Delta p\) with \(n=n_A\) fixed. Reducing \(Z(X)\) modulo
\(X^2-pX+n_A\) before scaling shows that \(L_{pp}\in F\).
The integral reduction in \(P,N\) gives \(v_F L_{pp}\ge2\rho\), so
\[
 v_F(c_A L_{pp})\ge 2\rho-b/2=\delta-r/4\ge0 .
\]
Even at \(S=b+4j\), replacing \(Z(c_A)^{-1}\) by one in
\(c_A L_{pp}/Z(c_A)\) incurs an error of order at least
\(2\delta-r/4>0\), since \(v_F(Z(c_A)-1)\ge\delta\).
The trace of \(c_A L_{pp}\) is \(p_A L_{pp}\), of order at least
\(\delta-r/4+j/2>0\) by \eqref{calc:105j}. The first differentials in \eqref{calc:105l} therefore give \(4\Delta p\) with the single subtraction \(4\alpha\) above. This proves \eqref{calc:106k}, including \(r=0\). These differential estimates also give the calculation for the odd \(S=s<8j\) above: replace \(h\) in the estimates by \(k=s/4\) and \(I\) by \(\lceil k\rceil-j\ge k-j\). The bounds are in extended ground valuations and the corrected quartic increment is strictly above the ordinary midpoint.

\proofstep{4}{Full comparison for primitive quartic defining fields}\hypertarget{proofstep:3619497}{} 

Combining \eqref{calc:105a} with the two shapes just proved, every induced core of least break \(j\) in \(3j\le b\le4j-1\) matches whenever \(4\max(s/4,h)\ge b+4j\). Move a lower scalar to the source as in \eqref{calc:20}. Since \(b+4j\le8j-1\le16e-1\), this covers all such tests if \(s\ge16e-1\). We use \eqref{calc:102b} for the remaining ramified induced cores, Proposition~\ref{calcs:D1.52} for primitive cores and the original scalar and unramified comparisons. The inverse
on each fixed presentation is Proposition~\ref{calcs:D1.55}.
\end{proof}

\subsection{The scalar correction and the stationary quotient}

\begin{proposition}[Scalar correction for every totally ramified quartic field]\label{calcs:D1.55}
Let \(D/F\) be a totally ramified quartic field, put
\(w=\delta_{D/F}-3\), and let \((\beta,\Lambda)\) be a compact
presentation of odd minimum Swan conductor \(s>6w\).
Write \(\Lambda_D=\Lambda|_{D^\times}\) and let \(\Delta_D\)
be the permutation determinant. There is a unique character
\(\mu_D\) of \(D^\times\) such that
\begin{equation}\label{calc:107a}
\fitmath{.86\linewidth}{\mu_D|_{U_D^{2w+1}}=1,\qquad
 \mu_D|_{F^\times}=\Delta_D,\qquad \theta=\Lambda_D\mu_D}
\end{equation}
and induction of \(\theta\) gives the correct standard factor and
every signed scalar twist. The induced parameter is irreducible
of Swan conductor \(s\) with the prescribed determinant. At fixed
embedded \(\beta\) the map \(\Lambda_D\mapsto\theta\) is a bijection
of field-character labels. Independence of presentations and
quadratic tests are treated separately.
\end{proposition}
\begin{proof}
\proofstep{1}{Scalar rectification for totally ramified quartics}\hypertarget{proofstep:3620938}{}  We determine the values of
\(\mu_D\) on the scalar endpoints and check their exact relations.
The same argument applies whether or not \(D/F\) has a quadratic
intermediate field.

\proofstep{2}{Gaussian expression for the endpoint values}\hypertarget{proofstep:3621931}{} 

Let \(m=(s+1)/2,\ l=m-w\), so \(l\ge2w+1\). We use the raw additive character of conductor \(\pp_D^{1-w}\). The true refinement on \(\pp_D^l\) has the form
\begin{equation}\label{calc:107b}
\fitmath{.86\linewidth}{Q_\Lambda(x)=\psi_D(\beta x)/\Lambda_D(1+x)
             =\psi_D(\beta x^2/2-u_Dx).}
\end{equation}
Indeed \(2l\ge m,\ 3l\ge s+1-w\) imply that its polar is exactly \(\psi_D(\beta xy)\), by evaluating \(1+xy/(1+x+y)\) on the ordinary group. Divide by the homogeneous quadratic character and use trace duality. Its triviality at grade \(m\) is precisely \eqref{calc:32}. Conversely any such \(u_D\) occurs: change the character on \(U_D^l/U_D^m\) by the required additive character and extend. This quotient is additive since \(2l\ge m\). The ambiguity for the fixed label is the annihilator of \(\pp_D^l\). For a ground character of positive height \(h\) and ordinary coefficient \(t\), the identical proof uses \(m_t=\lfloor h/2\rfloor+1,\ l_t=\lceil h/2\rceil\), and \(w_F=0\). The cases \(h=1,2\) satisfy \(2l_t\ge m_t,\ 3l_t\ge h+1\) as well.

For every ground \(t\ne0\) put \(h=-v_Ft\), including \(h\le0\), and choose \(u_t\) by \eqref{calc:32} on \(\pp_F^{m_t}\). This prescription is additive there even for a fractional ideal. At zero use \(u_0=0\) and omit the scalar. Define \(G_M\) by the right side of \eqref{calc:26} with offset \(u\), that is
\(G_M(a,u)=\gamma_F(Q_{M,a})\,\psi_M(-u^2/(2a)).\)
For \(h>0\) all choices of \(u_t\) are realized by ordinary scalar labels. The desired endpoint values, before proving that they form a character, are
\begin{equation}\label{calc:107c}
\fitmath{.86\linewidth}{r(\beta+t)=\lambda_{D/F}\,
    G_D(\beta+t,u_D+u_t)\,
    \begin{cases}
       1,&t=0\text{ or }4h<s,\\
       G_F(t,u_t)^{-4},&4h>s ,
    \end{cases}
 \qquad r(g)=\Delta_D(g)\quad(g\in F^\times).}
\end{equation}
Here \(r\) initially denotes prescribed values on generators. To see the normalization directly, if an eventual correction kills \(U_D^l\), its factor on each stationary support below is trivial. The normalized character integral \(K_D\) contributing to \eqref{calc:34} can therefore be computed with the original compact label. Induction and the compact scalar formulas in Lemma~\ref{calcs:D1.5-204-10351} give precisely \eqref{calc:107c}: in the upper branch the scalar reference is the fourth power of the actual scalar standard factor. The matrix computation there uses \(2h\ge m\) in the upper branch and \(4h<s\) in the lower; the additional gap assumptions were used only for cancelling the arithmetic phases. For a tame or unramified scalar the unit phase is unchanged and the endpoint is that at zero.

Here is the stationary calculation without a logarithmic range. In the lower branch use grade \(m\) on \(D\), giving residual grade \(l\). In the upper branch use grade \(2h\), giving residual grade \(l'=2h+1-w\ge l\). The norm character of a scalar is ordinary at \(t\) on the indicated groups: in the upper equality case the trace has order \(>h/2\) by the trace ideal and the second coefficient has order \(>h\). Indeed all four conjugates have the same leading term by transitivity of wild inertia and \(\binom42\) is even. The lower inequalities follow from \(2m>s>4h\). The upper grade is at least \(m\).

On the residual group of grade \(L=l\) or \(l'\), one has \(v_F(\Tr_D x)\ge\lceil(L+w)/4\rceil>h/2\), and the higher norm increments have order at least \(L/2>h/2\). All terms of degree at least three have order \(>h\): use \(3l>s\) in the lower case and \(3(2h+1-w)>4h\) in the upper, since \(h>s/4>3w/2\). Therefore the scalar part of the normalized unit phase is
\(\psi_F(-t e_{2,D/F}(x))=\psi_D(t x^2/2-u_t x).\)
This identity also holds formally for \(h\le0\), when both sides are one. Multiply by \eqref{calc:107b}. The Gaussian character is trivial on the ordinary subgroup and its polar annihilator is exactly the same residual ideal. Translation by that subgroup localizes the full Gaussian to this ideal, just as in the Tate sum. The positive normalizations disappear since both phases have modulus one. The ground scalar integral itself is \(G_F(t,u_t)\) by the identical midpoint argument.

For the upper denominator, \eqref{calc:35} and cancellation of the two ground square-completion phases give
\(\lambda_{D/F}G_D(t,u_t)/G_F(t,u_t)^4=\Delta_D(t).\)
The same scalar unit phase on the upper support computes \(G_D(t,u_t)\) without the source. Thus \eqref{calc:107c} is independent of every scalar offset and of the representative for \eqref{calc:107b}, with no restriction on the conductor of the scalar. In particular
\begin{equation}\label{calc:107d}
\fitmath{.86\linewidth}{\frac{r(\beta+t)}{r(\beta)}=1\quad(s-4h>2w),\qquad
 \frac{r(\beta+t)}{\Delta_D(t)}=1\quad(4h-s>2w).}
\end{equation}
For the first equality \(L/2>h\) kills the second coefficient, and for the second \(l'\ge m\) makes \(Q_\Lambda\) trivial on the upper support.

Finally a change \(u_D\mapsto u_D-\beta a\), \(v_Da\ge l\), gives exactly \eqref{eq:calculation-73} with \(t_c=\beta/(\beta+c)\). In the Gaussian quotient the scalar offset enters as \(\psi_D(u_c t_ca)=\psi_F(c(\Tr_D(t_ca))^2/2)\), since the trace has grade \(>h/2\) (use \(v_D(t_c)=\max(0,4h-s)\)). This proves \eqref{eq:calculation-73} for the prescribed values before any correction is known. All source offsets in \eqref{calc:32} differ in this way, by trace duality. In particular the lattice argument for exact relations below uses genuine offset independence.

\proofstep{3}{The range of the scalar Gaussian identity}\hypertarget{proofstep:3627633}{}\hypertarget{proofstep:3627710}{}  The formal Gaussian statement below holds for every totally ramified quartic over a finite extension of \(\mathbf Q_2\), at every odd \(s>0\) with \(v_D\beta=-s\). This includes the case of no quadratic intermediate. We use \eqref{calc:32} to specify the source offset on grade \(m=(s+1)/2\), and the analogous ground offsets in \eqref{calc:107c}, with the \emph{formal} Gaussian values. The ordinary Tate interpretation in \eqref{calc:107a} still has its own hypotheses. To apply the relation at \eqref{calc:144a} or Proposition~\ref{calcs:D5.6} use the actual localized phase there, including its separate correction for the cubic and fourth norm.

To justify the offset step uniformly, varying the source offset by \(-\beta a\), \(v_Da\ge m-w\), changes the completed square by \eqref{eq:calculation-73} on the full additive space. Put \(T_t=\beta/(\beta+t)\). In ground grades,
\[
 v_F\Tr_D(T_t a)\ge
 \left\lceil\frac{m+\max(0,4h-s)}4\right\rceil>h/2,
\]
since \(m=(s+1)/2\) and \(4h\ne s\).
The scalar linear term therefore changes the trace-square term exactly to \(t e_2(T_t a)\) by \eqref{calc:32}. 
For the scalar variation put \(J_t=\pp_F^{\lfloor h/2\rfloor+1}\)
for \(t\ne0\). To localize the formal \(D\)-Gaussian take
\(I=m\) if \(4h<s\) and \(I=2h\) if \(4h>s\).
The source character is trivial on \(\pp_D^I\). The trace of
this ideal reaches \(J_t\), and \(v_F(e_2(x))>h\) there,
using the gain from the six pair products at \(I=2h\).
Thus the scalar quadratic character is trivial there as well.
The polar annihilator has grade \(m-w\) or \(2h+1-w\),
respectively. Its trace reaches grade \(\lceil m/4\rceil\)
or \(\lceil(2h+1)/4\rceil\), hence lies in \(J_t\) in either case.
Translating by \(\pp_D^I\) restricts the Gaussian integral to
this annihilator. A change by \(J_t^\perp\) in \(u_t\) therefore
does not alter the \(D\)-factor, even for fractional residual ideals.

Only the fourth power of the pure scalar reference is needed. For a change \(v\in J_t^\perp\) put \(y=v/t\), of grade at least \(\lceil h/2\rceil\). The change of its Gaussian index with offset is the value or reciprocal of \(x\mapsto\psi_F(tx^2/2-u_t x)\) at \(y\), up to replacing \(y\) by \(-y\). This value has fourth power one: \(2y\in J_t\), and \(\psi_F(ty^2)^2=1\). When \(h\) is even the individual value can vary. These are compact Gauss integrals on additive lattices, also when the residual lattice contains nonintegral elements. A zero endpoint has no scalar input. For tame tests one can use the zero endpoint. Equations \eqref{calc:107f} and \eqref{eq:calculation-75}--\eqref{calc:10} now remove all source-offset dependence of an exact relation. The last trace estimate there is \(-s+2(m-w)+2w=1\), with no positivity requirement on \(m-w\).

Let \(F,D,s,\beta\) be as above. Write \(e=v_F(2)\),
\(w=v_D(\mathfrak D_{D/F})-3\), \(B=v_F\beta\)
and \(P(X)=N_D(X-\beta)\).
Valuations without a subscript on algebraic extensions extend \(v_F\).
Write \(n=N_D\beta\) and \(d_D\) for the discriminant square class.
The character \(\Delta_D=(d_D,\cdot)_F\) need not be unramified.

Consider the scalar prescription of \eqref{calc:34} for the quartic, regarded
first as a list of values to be checked. Denote those values by
\(r(\beta+t)\), with \(r(g)=\Delta_D(g)\) on the ground field.
For an arbitrary finite list put
\begin{equation}\label{calc:107e}
\fitmath{.86\linewidth}{f(X)=g\prod_i(X+t_i)^{m_i},\qquad
 g\in F^\times,\quad t_i\in F,\quad m_i=\pm1,\qquad f(\beta)=1 .}
\end{equation}
Repeated occurrences are allowed. Call \(t_i\) lower if \(v_F t_i>B\),
including zero, and upper if \(v_F t_i<B\). There is no equality.
Set
\begin{equation*}
\fitmath{.987\linewidth}{L=\sum_{\rm lower}m_i,\qquad
 G=g\prod_{\rm upper}t_i^{m_i}.}
\end{equation*}
Valuations give \(v_FG=-LB\), hence \(L=4\ell\) for some integer
\(\ell\), and \(v_FG\equiv\ell\bmod2\).

We prove that the product in \eqref{calc:107e} has value one. The proof
uses an identity for rational functions evaluated in the critical field
of \eqref{calc:78b}. No restriction is placed on the distances between distinct
shifts.

\proofstep{4}{Reduction to the critical pencil}\hypertarget{proofstep:3631740}{} 

First the label argument \eqref{eq:calculation-73}--\eqref{calc:10} requires no single-break assumption
for an exact relation. Write \(f-1=P U\), with \(U\in F(X)\) having
no pole on the circle \(v(X)=B\). The valuation on Laurent expansions
at this radius is the minimum of the valuations of the terms. Every
ground linear factor has one strictly dominant term, so all its
inverses have convergent geometric expansions there. By the
multiplicativity of the Gauss valuation,
\(v_B(U)\ge-4B,\qquad v_B(U')\ge-5B .\)
Indeed \(v_B(f)=0\), \(v_B(P)=4B\). We include \(U=0\) with infinite
valuation. The identity \(v_D(P'(\beta))=3v_D\beta+w\) follows by
scaling \(\beta\) or its reciprocal to a uniformizer, then taking the
three conjugate differences. Hence
\begin{equation}\label{calc:107f}
\fitmath{.86\linewidth}{T_0=\beta f'(\beta)=\beta P'(\beta)U(\beta)\in\pp_D^w,
 \quad
 [Y^2]f(\beta(1+Y))-
       \frac{\beta P^{[2]}(\beta)}{P'(\beta)}T_0
      =\beta^2P'(\beta)U'(\beta)\in\pp_D^w .}
\end{equation}
These are precisely \eqref{eq:calculation-74} and \eqref{eq:calculation-76}. The rest of \eqref{eq:calculation-75}--\eqref{calc:10} uses only the
valuation basis and the trace ideal, and proves independence of the
product under every change of the source label. Independence of each
scalar midpoint follows from its individual stationary formula. In
particular these arguments do not presuppose that the prescribed
values form a character.

We use the inverse product in \eqref{calc:107e}, including the factor \(\Delta_D(g)^{-1}\). Its Gaussian list
has one \(D\)-row of sign \(-m_i\) at \(\beta+t_i\), and four
\(F\)-rows of sign \(m_i\) at each upper \(t_i\). It has the source
input and the independent nonzero scalar inputs. The constant supplied by
\eqref{calc:35} is the index of
\begin{equation*}
\fitmath{.987\linewidth}{(1+\sum_i m_i)T_D-V_D(g),
 \qquad T_D=V_D(1),\quad V_D(a)=Q_{D,a}-4Q_{F,a}.}
\end{equation*}
With \(J\) the direct sum of the midpoint ideals,
polarizing the offset independence gives \(S(J^\perp)\subset J\)
in the notation of \eqref{calc:42}. The source diagonal of
\(SM_a\) is \(-T_0\). The scalar input of occurrence \(i\)
has diagonal
\[
 m_i\left(4\mathbf1_{v_Ft_i<B}-
          \Tr_D\frac{t_i}{\beta+t_i}\right)
 \qquad(t_i\ne0).
\]
This has positive order on either branch. The mixed entries gain
at least \(\lvert B-v_Ft_i\rvert/2\) in the weights of
\eqref{calc:42}, and no two independent scalar inputs share a row. Thus the
lattice calculation of \eqref{calc:42} applies. Its first two identities and
the block completion of \eqref{calc:45} are insensitive to virtual rank. Here
the endpoint contribution before the constants has virtual rank
\(-4L\).

Here is a direct proof of the lift bound for \eqref{calc:100c}--\eqref{calc:100f}. In grades \(4v_F\), put \(q(x)=e_{2,D/F}(x)\). Then
\(v_D q(x)\ge 2v_D x+1 .\)
Indeed the four embeddings have the same leading term on \(x\), since wild inertia is transitive and acts trivially on the associated grades. The six pair products therefore sum to zero in the initial grade. Take the valuation basis \(1,\pi_D,\pi_D^2,\pi_D^3\). In the quadratic polynomial for \(q\) place each cross coefficient in just one triangle of a bilinear lift \(B_q\). Diagonal coefficients have the stated gain, and the polar \(\Tr(x)\Tr(y)-\Tr(xy)\) gains at least \(w\ge1\). Thus
\(v_D B_q(x,y)\ge v_Dx+v_Dy+1 .\)
Write \(B_q(x,y)=\Tr_{D/F}((Lx)y)\). Testing on \(y\) of grade at least \(-v_Dx\) gives \(v_D Lx\ge v_Dx+1-w\) by trace duality. The transpose has the same bound. Hence the lift loss in ground units is at most \((w-1)/4<w/4\). This replaces the ordered-pair field argument and works also for a primitive quartic with increment \(1/3\). More generally a diagonal gain \(g\le w\) gives loss at most \((w-g)/4\), in particular \(u/4\) when \(w=3u,\ g=2u\).

After splitting the four-ground blocks of \eqref{calc:100d}, the full polynomial
on the \(D\)-rows \(z_i\) is
\begin{equation*}
\fitmath{.987\linewidth}{-\Tr_D\left(\beta\,
       \frac{(\sum_i m_i z_i)^2+\sum_i m_i z_i^2}{2}\right)
 +\sum_i m_i t_i e_{2,D/F}(z_i)
 +\sum_i c_i t_i(\Tr_D z_i)^2 ,}
\end{equation*}
where the trace in the first term applies to the whole product.
The \(c_i\) are the integral coefficients of \eqref{calc:100c}--\eqref{calc:100d}. Put
\(b_i^*=\min(B,v_Ft_i)\) and use weights \(b_i^*/2\).
The trace-square lifts have normalized order at least \(w/4\)
by the trace ideal. After omitting these terms the first summand has
an integral numerator after division by two, and the second has the
strictly smaller lift loss just proved.

As in \eqref{calc:100f}, put
\begin{equation*}
\fitmath{.987\linewidth}{R=P-XP',\quad R(\rho)=0,\quad K=F[\rho],\quad
 \gamma=-9P'(\rho)/R'(\rho),\quad
 T=\iota\Tr_D-I,\quad A=-T^{-1}m_\beta .}
\end{equation*}
The proof of \eqref{calc:78b} uses the trace ideal and \(w>0\). Indeed
\(A=\beta-\iota\Tr_D(\beta\,\cdot)/3\)
as an operator, with strictly higher-order second term. Its
valuation basis from \(1,A1,A^21,A^31\), characteristic polynomial
\(-R/3\) and simultaneous transfer \eqref{calc:100f} therefore apply unchanged.
The remaining matrix over \(K\) is
\(C_K=\diag(m_i(\rho+t_i))+\rho mm^{\mathsf T}.\)
Its determinant correction is \(1+\rho f'(\rho)/f(\rho)\), a unit
since its residue is \(1+L=1\bmod\pp_K\). The rank-one
inverse formula bounds its entries in positions \(i,k\) below in
valuation by \(-(b_i^*+b_k^*)/2\). Indeed the diagonal inverse has
valuation \(-b_i^*\) and the extra term has valuation
\(B-b_i^*-b_k^*\). The same bound holds for the raw inverse via the
isometric valuation basis of \(A\) and the unit-order inverse of
\(T\). The weighted Newton proof of \eqref{calc:85i} removes every trace square.
The identical argument for one pure upper reference block justifies
\eqref{calc:100l}.

Consequently, by \eqref{calc:100l} and the rank-zero identity for \(\lambda\)
modulo \(I^2\), the inverse product is the index of
\begin{equation}\label{calc:107g}
\fitmath{.86\linewidth}{{\Tr_{K/F}\bigl(\langle\gamma/2\rangle\,\mathcal D_K\bigr)
   +L T_D-\lambda_F(G)T_D,\qquad
 \mathcal D_K=[C_K]-\sum_{\rm upper}m_i\langle t_i\rangle .
 }}
\end{equation}
Here \(\lambda_J(a)=\langle a\rangle-\langle1\rangle\) in \(W(J)\).
The ground determinant term remains even for a unit \(G\).

\proofstep{5}{Constants in the critical-pencil reduction}\hypertarget{proofstep:3638136}{}  For a scalar shift of either sign \(m_i=\pm1\) the source term in \eqref{calc:45} has diagonal coefficient \(-(1+m_i)/2\) and pair coefficients \(-m_im_k\) against \(\beta\). The Schur complement of the four ground variables gives \(c_{m_i}=-(m_i+1/(1-4m_i))/2\). For \eqref{calc:100l} the extra square is a shear along the common vector with all entries one, isotropic for \(-m_iQ_{D,t_i}+m_i\sum Q_{F,t_i}\). Its polar pairing with a variable is \(m_i t_i(-\Tr_D z+\sum f_\nu)\). This verifies the sign of the reference. Normalizing the single combined block by the weights \(b_i^*/2\), the inverse bound above and the lift estimate give a strictly positive Newton surplus of at least \(1/4\) in \eqref{calc:85i}.

For an independent check of \eqref{calc:100f}, \(A\) is self-adjoint for \(\Tr_D(xTy)\) and differs from multiplication by \(\beta\) by an operator of strictly higher order. The rank-one inverse formula gives
\begin{equation*}
\fitmath{.987\linewidth}{(X-A)^{-1}1=-\frac{3P(X)}{R(X)(X-\beta)},\qquad
 \Tr_D(T(X-A)^{-1}1)=-9P'(X)/R(X).}
\end{equation*}
The residues of the latter at the four roots give the weight \(\gamma\) exactly. Pairing powers of \(A\) with each other now gives both forms of \eqref{calc:100f}. Finally the induction and ground constants in the inverse relation are \((1+\sum m_i)T_D-\langle g\rangle T_D\) by \eqref{calc:35}. Subtracting the upper references \(m_i\langle t_i\rangle T_D\) leaves \(L T_D-\lambda_F(G)T_D\) since \(I^3(F)=0\). This explains why the ground character in \eqref{calc:107g} survives the reduction.

\proofstep{6}{An isotropic subgroup in the critical field}\hypertarget{proofstep:3639799}{} 

Choose \(z=\kappa\rho^\epsilon\) with \(\epsilon=1\) if
\(v_D\beta\equiv1\bmod4\), \(\epsilon=-1\) otherwise, and
\(v_F\kappa=(1-\epsilon v_D\beta)/4\). Then \(z\) is a uniformizer
of \(K\). Its monic polynomial
\(G_z(Z)=Z^4+a_3 Z^3+a_2 Z^2+a_1 Z+a_0\)
is Eisenstein, and \(a_1,a_3\in2\pp_F\). In fact
\(R(X)=n-E_2X^2+2E_1X^3-3X^4\), where \(E_i=e_i(\beta)\).
For \(\epsilon=1\) the only possible odd coefficient is
\(-2\kappa E_1/3\), and for \(\epsilon=-1\) it is
\(2\kappa^3 E_1/n\). The trace bound \(v_FE_1\ge B+w/4\) gives
the claim. In either coordinate \(G_z'(z)/R'(\rho)\) is a ground
scalar times a square in \(K\), by differentiation, since the
reciprocal substitution contributes \(z^2\).

Put
\(S=\OO_F[z^2]+2\OO_K .\)
This is a complete local order. A unit of \(\OO_K\) in \(S\)
has inverse in \(S\), by geometric expansion after lifting its residue.
Every integral even Laurent monomial \(c z^{2i}\), \(c\in F\), is in
\(S\). Indeed \(z^4/\varpi_F\in S^\times\) by the bounds on the odd
coefficients, and the remaining exponent can be reduced to 0 or 2.
Every integral odd Laurent monomial is in \(z S\). Thus a Laurent
series convergent at \(z\), with integral terms and all odd terms
of \(K\)-grade at least \(4e+1\), belongs to \(S\).

We will use three facts, with the trace in the third taken on Witt
classes:
\begin{equation}\label{calc:107h}
\fitmath{.86\linewidth}{{\begin{aligned}
 N_{K/F}(S^\times)&\subset F^{\times2},\\
 (u,v)_K&=1\qquad(u,v\in S^\times),\\
 \Tr_{K/F}\bigl(\langle1/R'(\rho)\rangle\lambda_K(u)\bigr)
   &=0\qquad(u\in S^\times).
 \end{aligned}}}
\end{equation}
Here and below a Hilbert symbol over an étale algebra means the
product of its component symbols.

Modulo \(K^{\times2}\), the group \(S^\times\) is generated by
ground units and the following three families:
\begin{equation*}
\fitmath{.987\linewidth}{1+t z^2,\qquad 1+s_1 z,\qquad 1+r/z,
 \qquad t\in\OO_F,\ s_1\in2\OO_F,\
                       r\in2\pp_F .}
\end{equation*}
Indeed the coefficients of \(z,z^3\) in the integral power basis
are divisible by two, as seen modulo two from \(G_z\). Remove the
unit even part first. The quotient lies in \(1+2\pp_K\).
Its even part can again be removed, now leaving just the odd
increments modulo \(\pp_K^{8e+1}\), since products of
increments in \(2\pp_K\) have higher grade. Finally use
\(z^3=-a_0/z-a_1-a_2 z-a_3 z^2\). The terms with coefficients
\(2a_1,2a_3\) disappear at this precision. Units of grade \(>8e\)
are squares.

The norms of \(1+s_1z\) and \(1+r/z\) are in
\(1+\pp_F^{2e+1}\), by the coefficients of \(G_z\),
using \(G_z(-r)/a_0\) for the latter. For the even factor take
\(t\ne0\), let \(L_1=F[\alpha]\) be the quadratic étale algebra
defined by \(\alpha^2=-t\), and set
\begin{equation*}
\fitmath{.987\linewidth}{C=N_{K\otimes L_1/L_1}(1+\alpha z)
   =1+a_2\alpha^2+a_0\alpha^4-a_3\alpha-a_1\alpha^3=C_0+C_1 .}
\end{equation*}
Here \(C_0\) is the even part and \(C_1\) the odd part. If
\(d=v_F t\), then
\(v_F(C_0-1)\ge1+d,\qquad v(C_1)\ge e+1+d/2 .\)
Hence \(N_K(1+t z^2)=C_0^2-C_1^2\) is square. This proves the first
line of \eqref{calc:107h}.

Ground-unit pairings vanish by projection, and two deep factors
have trivial pairing by the strict Hilbert filtration. Two even
factors pair trivially by the affine Steinberg identity used for
\eqref{calc:100ac}, here in the variable \(z^2\), since both norms are square
and two ground entries pair trivially after degree-four restriction.
The same conclusion for equal parameters follows from
\((u,u)=(u,-1)\).

For the mixed pairs use projection from \(K\otimes L_1\) to \(K\).
The affine Steinberg identity, now over \(L_1\), gives
\((1+t z^2,1+s_1 z)_K=(C,1-s_1/\alpha)_{L_1}.\)
The term with \(N_K(1+s_1 z)\) is one. The even part \(C_0\)
pairs with \(N_{L_1/F}(1-s_1/\alpha)=1+s_1^2/t\).
Its two increment orders sum to at least \(1+2e\).
The factor \(1+C_1/C_0\) pairs trivially with \(1-s_1/\alpha\)
since the corresponding orders sum to at least \(2e+1\) as well.
The strict filtration argument is valid even if one increment has
nonpositive order, since then the other factor is a square.
For the last type use \(1+r/z=(r/z)(1+z/r)\) and
\((1+\alpha z,z)=(1+\alpha z,-\alpha)\). This gives
\begin{equation*}
\fitmath{.987\linewidth}{(1+t z^2,1+r/z)_K
   =(C,1-r\alpha)_{L_1}\,(N_K z,1-r\alpha)_{L_1}.}
\end{equation*}
Indeed \(N_K(1+z/r)\) has the square class of \(N_K z\).
The norm \(1+r^2t\) of \(1-r\alpha\) is square, and the remaining
odd-part symbol is trivial by the same strict bound. Coincident
affine parameters in these calculations are obtained by continuity
in \(s_1,r\), or simply by avoiding the finitely many exceptional
parameters before taking the limit. This proves the second line of
\eqref{calc:107h}.

For the third line we may replace \(R'(\rho)\) by \(G_z'(z)\) up to
a ground weight and a square. The coefficient functional
\(\Tr_{K/F}(y/G_z'(z))\) takes the coefficient of \(z^3\)
in \(y\) reduced modulo \(G_z\). Its square form is hyperbolic by
the isotropic plane spanned by \(1,z\). Multiplying the functional
by any of the listed generators gives a four-dimensional form of
the same signed determinant by the first line of \eqref{calc:107h}. It has an
isotropic vector \(1\) for a ground or linear or even generator,
and \(z\) for \(1+r/z\). It is therefore hyperbolic. The second
line of \eqref{calc:107h} implies \(\lambda_K(u)\lambda_K(v)=0\) for all units
of \(S\), so the assertion extends multiplicatively to all of them.

We claim that for \(a,A_1\in S\) with \(a\ne0\) and
\(v(aA_1)>0\),
\begin{equation}\label{calc:107i}
\fitmath{.86\linewidth}{(a,1+aA_1)_K=1.}
\end{equation}
Take \(a=a_0^*+\delta_a\) with \(a_0^*\) in the span of \(1,z^2\)
over \(\OO_F\) and \(\delta_a\in2\pp_K\).
Each nonzero even part is a square times a unit in \(S\), by its
even valuation and the Laurent monomial observation. The symbol
at \(a_0^*\) is thus trivial by \eqref{calc:107h}. For the variation, assume
\(A_1\ne0\) and use \((a,1+aA_1)=(-A_1,1+aA_1)\) by Steinberg.
The remaining factor is
\begin{equation*}
\fitmath{.987\linewidth}{\left(-A_1,1+\frac{\delta_a A_1}{1+a_0^* A_1}\right)_K .}
\end{equation*}
The calculation is valid for \(a_0^*=0\) by using the second-slot
unit \(1\) at that point. If \(v_K(A_1)\ge4e\), the increment has
grade \(>8e\). Otherwise the nonzero even part of \(A_1\) has its
same valuation and gives a trivial symbol by \eqref{calc:107h}. The ratio
of \(A_1\) to its even part has increment grade at least
\(4e+1-v_K(A_1)\), whereas the second increment has grade at least
\(4e+1+v_K(A_1)\). Their symbol is one by the strict filtration.
This proves \eqref{calc:107i}.

\proofstep{7}{The derivative identity for arbitrary rational products}\hypertarget{proofstep:3646694}{} 

Take any rational product \(H(X)\) of the following functions and
their inverses:
\begin{equation*}
\fitmath{.987\linewidth}{1+t/X\ (v_Ft>B),\qquad
             1+X/t\ (v_Ft<B),\qquad c X^{4j}\ (v_Fc=-4jB).}
\end{equation*}
Here \(j\) is an arbitrary integer and \(c\in F^\times\).
Its value \(h=H(\rho)\) is a unit. We use the notation
\begin{equation*}
\fitmath{.987\linewidth}{H^\natural=(XH)'(\rho),\qquad
             \chi(H)=(\rho h,H^\natural)_K .}
\end{equation*}
In the coordinate \(Z=\kappa X^\epsilon\), the Laurent series of
\(H\) has integral terms at \(z\), and its only term of valuation
zero has exponent divisible by four. At \(X=\rho\) the derivative
\(X\,d/dX\) acts by \(\epsilon Z\,d/dZ\). Consequently
\begin{equation*}
\fitmath{.987\linewidth}{H^\natural\in S^\times,\qquad
             \rho H'(\rho)/z\in S .}
\end{equation*}
For the first assertion the coefficient multiplier \(1+\epsilon m\)
for exponent \(m\) is even on odd powers. For the second, every
positive-grade even term gains at least \(4e\) by its exponent,
so its grade after division by \(z\) is at least \(4e+1\).
The valuation-zero exponent gives a gain of at least \(8e\) or
the term vanishes. The odd powers become integral even powers.
The assertions hold for negative exponents and for infinite
convergent geometric expansions.

The required multiplicative law is
\begin{equation}\label{calc:107j}
\fitmath{.86\linewidth}{{\qquad
  \chi(HJ)=\chi(H)\chi(J)\,(H(\rho),J(\rho))_K .
 \qquad}}
\end{equation}
Indeed let \(h=H(\rho),k=J(\rho)\) and write
\begin{equation*}
\fitmath{.987\linewidth}{a=h/H^\natural,\quad b=k/J^\natural,\qquad
 d=\frac{(HJ)^\natural}{H^\natural J^\natural}
       =a+b-ab=1-(1-a)(1-b)\in S^\times .}
\end{equation*}
By \eqref{calc:107h}, expanding the ratio of the two sides of \eqref{calc:107j} gives
\((a,b)_K\,(\rho ab,d)_K .\)
If \(b=1\), this equals one. Otherwise Steinberg applied to the
two elements \(a(1-b)/d,b/d\) of sum one gives
\((a,b)=(d,-ab(1-b))\). The remaining symbol is
\((d,\rho(b-1))_K\). Now \(1-a=z u_1,\ 1-b=z u_2\) with
\(u_1,u_2\in S\). Since \(\rho z\) is a ground element times a
square, its pairing with \(d\) is trivial by \eqref{calc:107h}. It remains
to pair \(u_2\) with \(1-z^2u_1u_2\), and this is \eqref{calc:107i}. This
proves \eqref{calc:107j}.

The one-factor values are
\begin{equation}\label{calc:107k}
\fitmath{.86\linewidth}{\begin{aligned}
 \chi(1+t/X)&=1,\\
 \chi(1+X/t)&=(N_K(1+\rho/t),-1)_F,\\
 \chi(cX^{4j})&=(N_K\rho,(1+4j)c)_F .
 \end{aligned}}
\end{equation}
The first follows from derivative one. For the second the derivative
is \(1+2\rho/t\). Its norm is square by \eqref{calc:107h}, so its pairing with
\(\rho\) vanishes by Steinberg at \(-2\rho/t\) and projection.
The affine identity for \(1+\rho/t,\ 1+2\rho/t\) leaves exactly
the displayed factor. The third follows by removing powers of four
and restricting ground symbols to a degree-four extension.

For the exact product \(f\) of \eqref{calc:107e}, write \(h=f(\rho)\) and
\(D_f=f^\natural\). Besides the identities just proved, the
specific relation \(f(\beta)=1\) gives
\begin{equation}\label{calc:107l}
\fitmath{.86\linewidth}{(P'(\rho),D_f)_K=1 .}
\end{equation}
To see this use \(f-1=P U\) as in \eqref{calc:107f}. At \(\rho\) one has
\(P(\rho)=\rho P'(\rho)\), so
\begin{equation*}
\fitmath{.987\linewidth}{D_f=1+P'(\rho)(X^2 U)'(\rho)=1+a A_1,\qquad
 a=\frac{P'(\rho)}{\rho^3 z},\quad
 A_1=\rho^3z\,(X^2 U)'(\rho).}
\end{equation*}
Both \(a,A_1\) are in \(S\), and \(A_1\in\pp_K\).
For \(a\) the terms in the numerator after division by \(\rho^3\)
are \(4,-3E_1/\rho,2E_2/\rho^2,-E_3/\rho^3\).
The \(E_1,E_3\) terms have grade at least \(w\) by the trace
ideal, using \(E_3=n\Tr_D(\beta^{-1})\).
After division by \(z\) their exponents are even and their
grades nonnegative. The degree-two elementary term has ratio
\(E_2/\rho^2\) of grade at least two, because \(E_2\) is ground
and \(v_D\beta\) is odd. The remaining odd grades are thus
at least \(4e+1\).

For \(A_1\) put \(V=X^4 U\). All terms of its Laurent expansion
have integral value at \(z\) by the Gauss bound in \eqref{calc:107f}. Now
\(A_1=z\,(X V'-2V)(\rho).\)
Each odd Laurent exponent becomes even, and each even exponent
gains the factor two before multiplication by \(z\). This proves
the assertions. Since \(\rho^3z\) is a ground element times a
square, \eqref{calc:107i} and the square norm of \(D_f\) prove \eqref{calc:107l}.

\proofstep{8}{Cancellation of the transferred class and ground character}\hypertarget{proofstep:3651228}{} 

For a nonzero lower shift put \(u_i=1+t_i/\rho,\ r_i=m_i\).
For an upper shift put \(u_i=1+\rho/t_i,\ r_i=-m_i\).
For a zero shift take \(u_i=1,\ r_i=m_i\). Write
\begin{equation*}
\fitmath{.987\linewidth}{\mathcal P_r=
    \sum_{i<j}r_i r_j\lambda_K(u_i)\lambda_K(u_j)
           +\sum_i\binom{r_i}{2}\lambda_K(u_i)^2,
 \qquad p_r=c_K(\mathcal P_r)}
\end{equation*}
where \(c_K\) is the Clifford sign on \(I^2(K)\). All repeated
and denominator contributions are included.

Complete the rank-one form of \eqref{calc:107g} using its bordered matrix.
The extra lines have class
\(\langle\rho\rangle-\langle\rho D_f/h\rangle\).
Each upper diagonal line minus its reference is
\(m_i\langle t_i\rangle\lambda_K(u_i) =-m_i\langle\rho\rangle\lambda_K(u_i)\)
by the Steinberg identity \((-\rho/t_i,1+\rho/t_i)=1\).
Since \(\prod_i u_i^{r_i}\) has square class \(h/G\), expansion
modulo \(I^3(K)=0\) gives the exact identity
\begin{equation}\label{calc:107m}
\fitmath{.86\linewidth}{\begin{aligned}
 \mathcal D_K
  &=\langle\rho\rangle
      \left(L+\sum_i r_i\lambda_K(u_i)-\lambda_K(D_f/h)\right)\\
  &=\langle\rho\rangle
       \left(L+\langle h\rangle(\lambda_K(G)-\lambda_K(D_f))
                         -\mathcal P_r\right).
 \end{aligned}}
\end{equation}
In particular the sign between the two one-fold classes in the
second line is fixed before transfer.

The multiples of \(L\) disappear after transfer because \(4\in I^2\)
and \(T_D,\Tr_{K/F}\langle\gamma\rho/2\rangle\in I\).
By \eqref{calc:100f} the second of these even-dimensional classes is
\(-Q_{D,\beta}\), with signed determinant \(d_D n\).
Thus the terms with \(\lambda_F(G)\) in \eqref{calc:107g} and \eqref{calc:107m} together
have Clifford sign
\((n,G)_F\,(N_K h,G)_F .\)
Indeed the signed determinant contribution \(d_D\) of \(T_D\)
cancels that of \(-Q_{D,\beta}\), with no restriction on its
ramification.

For the derivative term the third line of \eqref{calc:107h} gives
\begin{equation*}
\fitmath{.987\linewidth}{\Tr_{K/F}
       \left(\langle\gamma\rho h/2\rangle\lambda_K(D_f)\right)
     \ \in I^2(F),\qquad
 c_F=(\rho h,D_f)_K=\chi(f).}
\end{equation*}
In detail, the scalar multiplying \(1/R'(\rho)\) is
\(-9P'(\rho)\rho h/2\). The one-fold part transfers to zero,
and the two-fold part has its original sign under transfer by the
transfer argument of \eqref{calc:100ad}. The factor \(-9/2\) pairs trivially
by the square norm of \(D_f\), and \(P'(\rho)\) by \eqref{calc:107l}.
The pair term in \eqref{calc:107m} likewise retains its sign. Consequently
the whole class \eqref{calc:107g} is in \(I^2(F)\), with sign
\begin{equation}\label{calc:107n}
\fitmath{.86\linewidth}{(n,G)_F\,(N_K h,G)_F\,\chi(f)\,p_r .}
\end{equation}
Finally expand \eqref{calc:107j}--\eqref{calc:107k} on the product
\(f=G X^L\prod_i H_i(X)^{m_i}\), where \(H_i(\rho)=u_i\)
are the normalized linear functions above. The pair contribution
uses \(m_i\) before changing any signs. Replacing \(m_i\) by
\(-m_i\) at an upper occurrence changes its diagonal exponent by
\(m_i\bmod2\), exactly the factor \((N_Ku_i,-1)_F^{m_i}\)
of \eqref{calc:107k}. Thus, including the cross terms with \(GX^L\),
\(\chi(f)=(N_K\rho,(1+L)G)_F\,(N_K h,G)_F\,p_r .\)
Here \(N_K G\) and \(N_K(\rho^L)\) are squares. Substituting in
\eqref{calc:107n} and using \(N_K\rho=-n/3\) leaves
\begin{equation}\label{calc:107o}
\fitmath{.86\linewidth}{(-3,G)_F\,(-n/3,1+4\ell)_F =1 .}
\end{equation}
Indeed \(-3=1-4\) is the unramified class or a square, and
\(1+4\ell\) has the class of \((-3)^\ell\) by the residue
Artin--Schreier criterion. Since \(v_F n\) is odd and
\(v_FG\equiv\ell\bmod2\), the two signs cancel. This proves the
vanishing of \eqref{calc:107g} in \(W(F)\) and the required signed relation.

\proofstep{9}{Smoothness from four consecutive scalar valuations}\hypertarget{proofstep:3655078}{} 

The exact relations suffice to obtain a smooth correction without
any control on a presentation of an arbitrary element of \(D^\times\).
We use the elementary upper-unit value \(r(1+y\beta)=1\) when
\(v_D(y\beta)>2w\), from the upper stationary comparison. This is
the endpoint value divided by its ground value
\(\Delta_D(1/y)\), including that factor even when \(\Delta_D\)
is ramified.

Choose \(t\in F^\times\) such that \(Y=t\beta\) has
\(2w<g_0=v_DY\le2w+4\); in fact \(g_0\le2w+3\) by oddness.
Write \(\OO=\OO_F[Y]\), with integral basis
\(1,Y,Y^2,Y^3\) as an order. The four valuation classes are
distinct modulo four, so
\(\pp_D^{3g_0+4b}\subset\varpi_F^b\OO\)
for every nonnegative integer \(b\). Put \(s_i=\varpi_F^i\)
for \(0\le i\le3\) and \(D_0(Y)=\prod_i(1+s_iY)\).
For \(x\in U_D^N\), where \(N=4g_0+36\), solve the four equations
in the order \(\OO\)
\begin{equation}\label{calc:107p}
\fitmath{.86\linewidth}{\frac{\prod_i(1+(s_i+\epsilon_i)Y)-D_0(Y)}{Y}
                   =\frac{(x-1)D_0(Y)}Y\in\varpi_F^9\OO .}
\end{equation}
The left side is polynomial in the four \(\epsilon_i\) over
\(\OO_F\) in these coordinates. Its derivative at zero has
columns \(\prod_{j\ne i}(1+s_jY)\), with determinant up to sign
\(\prod_{i<j}(s_i-s_j)\), of valuation
\(\sum_{i<j}\min(i,j)=4\). The determinant form of Hensel's
lemma gives a solution with every \(\epsilon_i\in\pp_F^5\).
Explicitly, the inverse derivative loses at most four grades,
so an error of order \(r\ge9\) is corrected by an increment of
order at least \(r-4\), leaving an error of order at least
\(2(r-4)>r\). All derivative determinants retain valuation four.

Thus \(x\) is an exact quotient of four upper unit factors by four
such factors, each having known value one. Every factor has
positive increment of \(D\)-grade \(>2w\), since each scalar
multiplier is integral. Thus the subgroup generated by \(F^\times\) and the linear
endpoints contains \(U_D^N\). The character on the generated
subgroup defined by \eqref{calc:107o} is trivial on \(U_D^N\). This is an initial finite cutoff, used only to justify finite generation by successive cancellation. It need not be below the ordinary midpoint.

\proofstep{10}{Unit generation, cutoff and label inversion}\hypertarget{proofstep:3657353}{} 

One can now sharpen the cutoff and see uniqueness. Odd grades are
supplied by units on the two lines \(1+F\beta\) and \(1+F/\beta\),
and grades divisible by four by ground units. For \(n_0\equiv2\bmod4\)
take any positive odd \(k<n_0\). The numbers \(k,n_0-k\) belong
to the same odd progression modulo four. Thus \(y,z_1\) of these
grades can both be taken on the same line \(F\beta\) or \(F/\beta\).
Then
\begin{equation}\label{calc:107q}
\fitmath{.86\linewidth}{\frac{(1+y)(1+z_1)}{1+y+z_1}
             =1+\frac{y z_1}{1+y+z_1}}
\end{equation}
is a product of the prescribed units and realizes every nonzero
leading residue at grade \(n_0\). The denominator is one if the
two increments sum to zero. Taking \(k=1\) shows generation of
every missing grade, with no bound involving \(v_D(2)\). Together
with the ground residue units, the odd valuation of \(\beta\) and
\eqref{calc:107p}, this proves that the entire \(D^\times\) is generated by
the endpoints and ground elements.

For the sharper cutoff it is unnecessary for both of the increments in \eqref{calc:107q} to be deep. Take \(n_0\equiv2\bmod4,\ n_0>2w\), \(k=1\), so \(v_D(y)=1,\ v_D(z_1)=n_0-1\ge2w+1\). The last inequality uses that \(2w\) is even. The middle unit \(1+z_1\) has value one by \eqref{calc:107d}. We claim that \(1+y\) and \(1+y+z_1\) have identical values.

On the lower line write \(y=t/\beta,\ z_1=v/\beta\). Changing \(t\) to \(t+v\) changes only the phase \(-t e_2(x)\) on the residual lattice \(\pp_D^l\). Its change has \(D\)-grade at least
\(-s+n_0-1+2l=n_0-2w>0 .\)
On the upper line write \(y=u\beta,\ z_1=v\beta\), \(t=1/u,\ t'=1/(u+v)\). Then the height \(h\) is unchanged and \(v_D(t'-t)=-4h+n_0-2\). By the two upper stationary sums in \eqref{calc:107c}, the normalized unit value is the quotient of the phases of the sums of \(Q_\Lambda(x)\psi_F(-t e_2(x))\) and \(\psi_F(-t e_2(x))\) on the common residual lattice of grade \(2h+1-w\). The factor \(\Delta_D(t)\) has already been divided out in forming \(r(1+y)\). The change of each scalar exponent has grade at least
\(-4h+n_0-2+2(2h+1-w)=n_0-2w>0 .\)
This proves the claim in both cases. Thus the leading residue at every grade \(n_0\equiv2\bmod4\) above \(2w\) is realized with value one. Every odd grade above \(2w\) has this property by \eqref{calc:107d}. For a positive multiple of four above \(2w\), the ground grade is \(>w/2\), so \(\Delta_D\) is trivial there.
Indeed each positive upper group is normal and has equal orbit
sizes on the four embeddings. While it acts nontrivially
the permutation invariants have codimension at least two.
Integrating these codimensions gives \(w\), bounding the last
break by \(w/2\). The finite cutoff of \eqref{calc:107p} now gives, by successive residue cancellation,
\begin{equation}\label{calc:107r}
\fitmath{.86\linewidth}{{\mu_D|_{U_D^{\,2w+1}}=1.}}
\end{equation}
This is a character on all of \(D^\times\), since the endpoint subgroup was proved to be the full group. No continuity assumption on the original presentation of a unit was made.

\proofstep{11}{Construction and fixed-coefficient inverse}\hypertarget{proofstep:3660327}{} 

By \(2w+1\le l\), putting \(\theta=\Lambda_D\mu_D\) preserves every refinement used in \eqref{calc:107c}. The endpoint prescription and \eqref{calc:34} now give all signed scalar comparisons. The determinant is the required central character by restriction of \(\mu_D\). The line has Swan \(s-w\), and its induction has Swan \(s\). Above the last permutation break the four lines are conjugate with the same final break; \(s/4>w/2\) forces this to be \(s/4\). Integrality of Swan on each constituent and oddness of \(s\) prove irreducibility. The compact and arithmetic scalar conductors agree by the distinct depths, and unramified twists restore the full factors.

For uniqueness require the stated kernel and restriction. Every positive-height endpoint and the standard factor are prescribed by the scalar tests. At nonpositive height \(t\ne0\) the increment \(t/\beta\) has grade at least \(s>2w\), so the zero endpoint and the kernel give that value too. Generation proves uniqueness. All prescribed values use the label only through \(Q_\Lambda\) on \(\pp_D^l\). In the reverse direction take a line \(\theta\) ordinary at the fixed \(\beta\) on \(U_D^m\), compute the correction treating it as a field label there, and divide it out. The same refinement, and thus the same correction, is obtained on the resulting compact label. As usual the ordinary field character combines with the ordinary matrix character on the extended odd type. This gives the claimed inverse at fixed \(\beta\), proving \eqref{calc:107a}.
\end{proof}

\begin{lemma}[The stationary quotient for a quartic quadratic tower]\label{calcs:D1.56}
Let \(F\subset R\subset D\) be a totally ramified quadratic tower, with \(s>6w\) odd. For a ramified quadratic core of Swan conductor \(b\ge4j+1\), and all scalar translates, the signed comparison is reduced to its actual stationary quotient, with permutation factors retained. Its quadratic-form presentation is independent of the allowed choices; the vanishing of the remaining Witt class requires the derivative comparison.
\end{lemma}
\begin{proof}
Let \(F\subset R\subset D\) be a totally ramified quadratic tower, with breaks \(i,i'\) in the two steps and \(w=2i+i'\). We use \eqref{calc:107a} on the quartic compact presentation, with arithmetic line \(\theta\). Let \(H/F\) be ramified quadratic of break \(j\). We reduce the comparison for an induced quadratic core of odd
Swan \(b\) and all its scalar translates to a calculation in
\(W(F)\) under
\begin{equation}\label{calc:108a}
\fitmath{.86\linewidth}{s>6w,\qquad b\ge4j+1 .}
\end{equation}
Proposition~\ref{calcs:D1.57} will finish that calculation. We use the common field and ordinary coefficient \(c\) supplied before \eqref{calc:18}, with arithmetic line \(\xi\), compact field label \(\lambda_H\), and \(\mu_H=\xi/\lambda_H\). In particular \(-v_H c=b\). Absorb a scalar below \(b/2\) in this core. A scalar of height between \(b/2\) and \(s/4\), when the latter is greater, can be moved to the quartic, replacing \(\beta\) by \(\beta+q\) and twisting both labels by the scalar norm pullback. This is still an ordinary presentation: at grade \((s+1)/2\) all nonlinear norm terms are killed and the trace is in the scalar ordinary group. Its correction is the same by \eqref{calc:107a}, since all scalar comparisons are just permuted. The remaining scalar is absent, or has height \(h\) strictly greater than both depths. We use \(I=0,1\) respectively, taking \(q=0,\chi=1,u_q=0\) in the former case.

\proofstep{1}{The étale algebra and component conductors}\hypertarget{proofstep:3663854}{} 

Write \(E=D\otimes_F H,\ z=\beta+c+q,\ z_T=c+q\) and
\(\Phi=(\theta\circ N_{E/D})(\xi\circ N_{E/H})(\chi\circ N_{E/F}).\)
On an étale product use the product of local constants, the sum of traces and the product of norms. Then \eqref{calc:25}, after using the quadratic scalar comparison at \(q\) if present, is
\begin{equation}\label{calc:108b}
\fitmath{.86\linewidth}{\mathcal R_F=
 \frac{\lambda_{E/F}K_E(\Phi,z)}
      {\mu_D(N_{E/D}z)\mu_H(N_{E/H}z)}
             K_F(\chi,q)^{-8I},}
\end{equation}
where the last factor is omitted at zero. Indeed the upper multiplier of \eqref{calc:25} is the fourth power of \(\mu_H(z_T)/(\lambda_{H/F} K_H(\xi(\chi\circ N_{H/F}),z_T))\), giving precisely that denominator. The compact resultant proof uses the multiplication determinants of the two norms: its roots are indexed by all pairs of embeddings, and none of the sums vanishes by the strict depth orders. On the arithmetic side the same pairs occur by Mackey decomposition. In particular if \(H\subset D\) the two components are \(D\), with \(\xi\) and its conjugate pulled back to \(D\), and the induction constant is \(\lambda_{D/F}^2\). Otherwise \(E\) is a field, possibly with residue degree two. The conductor and trivial Euler factors are as in \eqref{calc:25} by the distinct depths, with tensor depth \(t=\max(s/4,b/2,h)\) (omit absent heights).

For a field factor \(M\) of \(E\) write \(r=e(M/F)\), \(a_E=(\delta_{M/F}-r+1)/r\), where \(\delta\) denotes different exponent. Both factors have the same invariants when split. In this paragraph put \(a_D=w/4,\ a_H=j/2,\ a_F=0,\ A=\max(a_D,a_H)\), and \(\ell=a_E-A\). Then
\begin{equation}\label{calc:108c}
\fitmath{.86\linewidth}{0\le\ell\le\tfrac12\min(a_D,a_H),\qquad t>4A,\qquad t>6\ell .}
\end{equation}
Indeed \(a_E\ge A\) by transitivity. With \(j_D=0\) for a split or unramified step over \(D\), and the relative break otherwise, \(a_E=w/4+j_D/8\). Restricting the quadratic character successively through the two steps gives
\(j_R\le\max(j,2j-i),\qquad j_D\le\max(j_R,2j_R-i')\le\max(2j,4j-w)\)
by the quadratic Herbrand functions. For \(j\le w/2\) this gives \(\ell\le j/4\), otherwise \(\ell\le w/8\). The strict inequalities follow from \eqref{calc:108a}.

On each factor choose the ordinary and residual grades
\begin{equation}\label{calc:108d}
\fitmath{.86\linewidth}{m_E=\lfloor r(t/2-\ell)\rfloor+1,\qquad
 L_E=rt+1-ra_E-m_E=\lceil r(t/2-A)\rceil .}
\end{equation}
Thus \(0<L_E\le m_E\). In the normalized valuation the relative trace to \(K=D,H,F\) gains at least \(a_E-a_K\), by the trace ideal formula, also on summing the two components. For an increment \(y\) of order \(R_0>t/2-\ell\), write \(S_i=e_{i,E/K}(y)\). The trace has order \(>t/2\) and the other increments have order at least \(2R_0>t/2\). The cost of \(S_2\) is killed for \(K=D,H\) since \(2\ell\le a_K\): the raw \(\psi_K\) kills terms of order \(>-a_K\). For \(K=F\) use
\begin{equation*}
\fitmath{.987\linewidth}{S_2=\Tr_{D/F}(N_{E/D}y)+e_{2,D/F}(\Tr_{E/D}y).}
\end{equation*}
The extra gain is at least \(\min(a_D,2(a_E-a_D))\ge2\ell\). Higher terms are killed because \(3R_0>t\). Thus the product is ordinary at \(z\) on this group. Its last nontrivial grade \(rt-ra_E\) belongs to that group, and Tate localization gives exactly the residual lattice of \eqref{calc:108d}.

\proofstep{2}{Exact Gaussian with arithmetic offsets}\hypertarget{proofstep:3667262}{} 

Write \(a=\beta,c,q\) for the coefficient of an input \(\phi=\theta,\xi,\chi\) on \(K=D,H,F\). We use its actual offset \(u_K\) from \eqref{calc:107b} on grade \(l_K=\lceil n/2\rceil-w_K\), where \(n=-v_K a,\ w_K=e(K/F)a_K\). For \(D\), \(\mu_D\) is trivial there. For \(H\) apply the proof to the arithmetic line: \(l_H=(b+1)/2-j\) satisfies \(2l_H\ge(b+1)/2,\ 3l_H\ge b+1-j\). It is unnecessary that \(\mu_H\) kill this grade.

For \(x\) on the residual lattice put \(R_1=L_E/r>t/4\). Since \(R_1+a_E\ge t/2\), the relative trace \(S_1\) has order at least \(t/2-a_K\), thus reaches grade \(l_K\). The remaining terms have order at least \(2R_1>t/2\), so they enter the ordinary group. The identity
\begin{equation*}
\fitmath{.987\linewidth}{3S_3=S_2\Tr x-S_1\Tr(x^2)+\Tr(x^3)}
\end{equation*}
gives order at least \(3R_1+a_E-a_K>t-a_K\); the same bound holds for \(S_1S_2\). Terms of degree at least four have order \(>t\). Dividing \(N(1+x)\) by \(1+S_1\) now gives exactly
\begin{equation*}
\fitmath{.987\linewidth}{\frac{\psi_E(ax)}{\phi(N_{E/K}(1+x))}
  =\psi_K(a S_1^2/2-u_K S_1-aS_2)
  =\psi_E(ax^2/2-u_Kx).}
\end{equation*}
The full Gaussian on the right after multiplication over the inputs is trivial on the ordinary subgroup. Its polar annihilator of that subgroup is precisely the residual lattice. Translation by the ordinary subgroup therefore localizes its integral to the same lattice as the normalized Tate integral. As in \eqref{calc:107c} the measures introduce only positive real factors and both normalized expressions have modulus one. Hence
\begin{equation}\label{calc:108e}
\fitmath{.86\linewidth}{K_E(\Phi,z)=G_E(z,u_D+u_H+Iu_q).}
\end{equation}
This also proves \eqref{calc:34} on \(H\) directly for positive scalar heights: use the same calculation with target \(H\), inputs \(H,F\), \(r=2,\ A=j/2,\ \ell=0,\ t=\max(b/2,h)>2j\). The ordinary quadratic term then has order \(>t\) even over \(F\). The original signed scalar comparison yields \eqref{calc:34}, since the compact quadratic endpoint has exactly the lower or upper normalization preceding \eqref{calc:25}. At zero use the standard factor; at nonpositive height the shift is killed in \(\mu_H\) since \(b\ge4j+1\). Its formal ordinary offset contributes one on the same support by the trace-square identity just proved, as in \eqref{calc:107c}. The quartic scalar endpoints use \eqref{calc:107c} itself. Finally \(K_F(\chi,q)^8=G_F(q,u_q)^8=1\) by \eqref{calc:86b}. These steps prove the endpoint formulas needed in the next calculation without raising the conductor.

\proofstep{3}{Exact presentations and offset independence}\hypertarget{proofstep:3669937}{} 

Return to \(a_K=\beta,c\) for \(K=D,H\), and write \(n_K=[K:F],\ s_K=-v_K a_K,\ m_K=(s_K+1)/2\). Keep \(I\) and the two possible scalar configurations above. The following argument is an identity for all offsets satisfying \eqref{calc:32}; it does not require a distinct compact realization for every offset. We use the full ground restrictions \(\Delta_D,\kappa_H\), even when \(\Delta_D\) is ramified.

Choose exact presentations
\begin{equation}\label{calc:108f}
\fitmath{.86\linewidth}{\begin{aligned}
 P_D(X)&=N_{H/F}(X+c+q),\\
 P_H(X)&=N_{D/F}(X+\beta+q),\\
 P_K(a_K)&=f_K(a_K),\qquad
 f_K(X)=g_K\prod_i(X+t_{Ki})^{m_{Ki}},
 \qquad m_{Ki}=\pm1 .
 \end{aligned}}
\end{equation}
These presentations exist by scalar generation for the quartic and
by the two valuation classes in the quadratic field. Repeated shifts
are allowed. In the scalar-leading case keep the extra factor at
\(z_T\) in \eqref{calc:25} separately. Equivalently subtract four copies of
the scalar endpoint \(c+q\) in the presentation on \(H\).
The choice in \eqref{calc:108f} makes the variation of the full norm transparent.

For a field input \(K\) at \(a=a_K\), let \(u_K\) be any offset
satisfying \eqref{calc:32}, and put
\(Q_K(x)=\psi_K(a x^2/2-u_Kx).\)
Thus \(Q_K\) is one on \(J_K=\pp_K^{m_K}\) and has polar
character \(\psi_K(a xy)\). This definition is valid on the whole
additive field. On the actual stationary lattice it gives the phase
of the corresponding label. The difference between two allowed
offsets is exactly \(-ab\) with \(v_K b\ge m_K-w_K\), by trace
duality. The scalar offsets use their own midpoint ideals as in \eqref{calc:32}.

We prove that for fixed coefficients the complete signed expression
\eqref{calc:25}, with its scalar-leading multiplier and the substitutions
\eqref{calc:26}, \eqref{calc:34}, \eqref{calc:108f}, is independent of every offset. In particular it
is independent of the two field labels and of the dominating scalar
label. We will separate the two embedding coordinates even if the
normal closures intersect.

\proofstep{4}{Variation at one field input}\hypertarget{proofstep:3672047}{} 

Change \(u_K\) to \(u_K-ab\). First let \(K'\) denote the other
field with combined coefficient \(a'=a_{K'}+q\) and offset
\(u'=u_{K'}+Iu_q\). We keep the same notation for a ground scalar
endpoint by taking \(K'=F,\ a'=t,\ u'=u_t\). For \(t=0\) put
\(u'=0\). Multiplication, inversion and trace in the next formulas
take place in \(K\otimes_F K'\). Set
\begin{equation*}
\fitmath{.86\linewidth}{y=\frac{ab}{a+a'},\qquad S=\Tr_{E/K}y,\qquad
 Y=\Tr_{E/K'}y ,}
\end{equation*}
where for a scalar endpoint \(E\) denotes \(K\) in these formulas.
If \(\lambda=-v(a),\ \lambda'=-v(a')\), then
\begin{equation}\label{calc:108h}
\fitmath{.86\linewidth}{v_K(S)\ge m_K-w_K,\qquad
 v(Y)\ \ge\
 v(b)+w_K/n_K+\max(0,\lambda'-\lambda)
          \ >\ \lambda'/2 .}
\end{equation}
Indeed if \(a\) is deeper expand \(y=b/(1+a'/a)\), and if \(a'\)
is deeper expand \(y=(ab/a')/(1+a/a')\). In each term the trace
to \(K'\) is the trace from \(K\) of a scalar multiple of a power
of \(a\) times \(b\), with the other factor pulled out. The trace
ideal contributes \(w_K/n_K\) throughout. The first estimate uses
the same series and integrality of the trace on the other factor.
The final strict inequality follows from
\(v(b)+w_K/n_K\ge\lambda/2+1/(2n_K)\).
For a zero scalar endpoint the terms involving \(a'\) or \(u'\)
are absent.

In particular the phase at \(Y\) for the other input is ordinary:
\(\psi_{K'}(u'Y)=\psi_{K'}(a'Y^2/2)\). For an unshifted field
or a ground endpoint this is its own midpoint law. If \(q\ne0\)
apply the field midpoint law at \(Y\), and the scalar law at
\(\Tr_{K'/F}Y\). The difference of the quadratic
terms is \(q\,e_{2,K'/F}(Y)\), of positive order by \eqref{calc:108h}.
This verifies the assertion also for the combined offset.

The variation of the joint Gaussian is therefore
\begin{equation}\label{calc:108i}
\fitmath{.86\linewidth}{\begin{aligned}
 V(P_K)
 &=\psi_E\big((u_K+u')y-(a+a')y^2/2\big)\\
 &=Q_K(S)^{-1}\,
      \psi_K\big(a\,e_{2,E/K}(y)\big)\,
      \psi_{K'}\big(a'e_{2,E/K'}(y)\big).
 \end{aligned}}
\end{equation}
Here \(P_K(X)=N_{K'/F}(X+a')\). In the two trace coordinates
we used \(S^2-\Tr_{E/K}(y^2)=2e_{2,E/K}(y)\) and the
corresponding identity for \(Y\). In particular, when \(H\subset D\)
the quadratic term over \(D\) is the product of the
two components, even though each component separately has degree
one over \(D\). For \(K'=F\) the formula reads
\begin{equation}\label{calc:108j}
\fitmath{.86\linewidth}{V(X+t)=Q_K(ab/(a+t))^{-1}
                    \psi_F\big(t\,e_{2,K/F}(ab/(a+t))\big).}
\end{equation}
It is the change of the scalar correction at \(a+t\) by \eqref{calc:34}.
The extra upper ground rows and all induction constants are fixed
in this variation.

\proofstep{5}{Exact relations and the ordered-pair trace}\hypertarget{proofstep:3674561}{} 

Fix \(K\) and write \(P=P_K,\ f=f_K,\ \Phi=P/f\).
Then \(\Phi(a)=1\). For \(p_a(X)=N_{K/F}(X-a)\) write
\(\Phi-1=p_a U\). The rational function \(U\) has no pole on the
circle \(v(X)=v(a)\), since all the scalar shifts have different
valuation and the numerator vanishes at every conjugate of \(a\).
At the Gauss valuation of this circle, \(v(\Phi)=0\): every linear
factor in numerator and denominator has a strictly dominant term
when split, and \(\Phi(a)=1\). Thus
\(v(U)\ge -n_K v(a),\qquad v(U')\ge-(n_K+1)v(a).\)
The valuation-basis different formula is
\(v_K p_a'(a)=(n_K-1)v_K a+w_K\).
For degree two or four it follows by scaling \(a\) or \(a^{-1}\)
to a uniformizer and comparing conjugate differences. Hence exactly
as in \eqref{calc:107f},
\begin{equation}\label{calc:108k}
\fitmath{.86\linewidth}{\begin{aligned}
 T&=a\Phi'(a)\in\pp_K^{w_K},\\
 E_2&=[X^2]\Phi(a(1+X))
   \equiv\frac{a p_a^{[2]}(a)}{p_a'(a)}T
                 \pmod{\pp_K^{w_K}} .
 \end{aligned}}
\end{equation}
Here \(p_a^{[2]}\) denotes the second Hasse derivative. The error
in the second line is \(a^2p_a'(a)U'(a)\). In particular
\(Q_K(Tb)=1\). These exact-relation bounds need no equality among
the ramification breaks of the source.

Write all split factors of \(\Phi\) as \(X+d_l\) with integer
multiplicities \(n_l\), suppressing the ground constant.
Set \(t_l=a/(a+d_l)\). The product of \eqref{calc:108i} and the inverse scalar
variations \eqref{calc:108j} is
\begin{equation}\label{calc:108l}
\fitmath{.86\linewidth}{Q_K(Tb)^{-1}\,
 \psi_F\left(\Tr_{K/F}(a b^2 E_2)
             +\sum_l n_l d_l\, e_{2,K}(t_l b)\right).}
\end{equation}
Indeed the coefficient of \(X^2\) in
\(\prod_l(1+t_l X)^{n_l}\) is
\(\sum_{l<r}n_l n_r t_l t_r+\sum_l\binom{n_l}2 t_l^2\).
In the last sum of \eqref{calc:108l} the elementary function is over all embeddings of
\(K\) with the value of \(d_l\) held fixed. The sum over \(l\)
includes every conjugate of the other input with multiplicity.
This rule holds for an arbitrary tensor product: over a splitting
field the primitive idempotents of \(K\otimes_F K'\) are indexed
by the Cartesian product of the two sets of embeddings. Relative
norms and traces fix one coordinate and use every value of the
other. In particular, if \(H\subset D\), both components are
retained. The term in \eqref{calc:108i} with coefficient \(a\)
supplies precisely the pair products internal to \(P\); the polar
law for \(Q_K\) supplies all remaining pair products, including
\(\binom{n_l}{2}\) for negative multiplicities.

For completeness the additive phase in \eqref{calc:108l} is trivial. Its
polar trace-product terms vanish by \eqref{calc:108h}, and the remaining
polar is \(\psi_K(a(T^2-T)bb')=1\) by \eqref{calc:108k} and the trace ideal. Here \(2E_2=T^2-\sum_l n_l t_l^2\) and \(d_lt_l^2=a(t_l-t_l^2)\). It suffices to test the
additive character on the valuation-basis lines \(b=t a^r\),
\(t\in F,\ 0\le r<n_K\), at grades at least \(m_K-w_K\).
Replacing \(E_2\) by its congruence in \eqref{calc:108k} costs grade at least
\(2v_K b-s_K+2w_K\ge1\) after trace. Write \(a_i,b_i,T_i\)
for the conjugates of \(a,b,T\), and \(X_i=a_i b_i\). The exact
divided difference of \(X/(X+d_l)\) and
\(p_a^{[2]}(a_i)/p_a'(a_i)=\sum_{k\ne i}(a_i-a_k)^{-1}\)
turn the remaining exponent into
\begin{equation*}
\fitmath{.987\linewidth}{\sum_{i<k}(X_i+X_k)
                 \frac{X_iT_i-X_kT_k}{a_i-a_k}.}
\end{equation*}
Expand \(T=\sum_h A_h a^h\) in the same valuation basis. Every
summand has \(K\)-grade at least \(w_K\). For \(l=r+1\) the
contribution of \(A_h\), divided by \(t^2A_h\), is
\begin{equation*}
\fitmath{.987\linewidth}{\sum_{\nu=0}^{l+h-1}
 \left(\Tr(a^{2l+h-1-\nu})\Tr(a^\nu)
                            -\Tr(a^{2l+h-1})\right).}
\end{equation*}
This is the sum over ordered pairs, with no division by two.
After restoring the multiplier, every term has grade at least
\(2v_Kb-s_K+w_K+w_K\ge1\) by the trace ideal. Thus \eqref{calc:108l} equals
one. We have proved
\begin{equation}\label{calc:108m}
\fitmath{.86\linewidth}{V(P_K)=\prod_i V(X+t_{Ki})^{m_{Ki}} .}
\end{equation}
The variation of the factor at the ground constant is one because the correcting character
has a fixed restriction to \(F^\times\), even when that restriction
is ramified. This proves cancellation of each field input.
Before simplifying the scalar-leading multiplier the variation at the additional
\(H\)-argument \(c+q\) cancels by its own instance of \eqref{calc:34}.

\proofstep{6}{Scalar inputs and the extra multiplier}\hypertarget{proofstep:3679024}{} 

Here is a direct offset check which also covers arbitrary independent
copies of a scalar probe. Let \(t\ne0,\ h=-v_F t\) and vary its
offset by \(v_0\in\pp_F^{-\lfloor h/2\rfloor}\). In a row
\(a+t\) of degree \(n_K\) put \(y=-v_0/(a+t)\).
If \(t\) is lower, then \(v(y)>\max(\lambda,h)/2\), where
\(\lambda=-v(a)\). The ordinary identities at \(y\) and
\(\Tr_K y\) reduce the row variation to
\(\psi_F(t e_{2,K/F}(y))=1\). This includes integral \(t\) when
formal scalar offsets are used.

If \(t\) is upper, put \(y_0=-v_0/t\). One has \(v(y)\ge h/2\)
and \(y-y_0\) has order \(>h/2\), so \(\Tr_K y\)
has order \(>h/2\) since \(n_K\) is even. Again the field row
varies by \(\psi_F(t e_{2,K/F}(y))\). The \(n_K\) ground copies
vary in total by
\begin{equation*}
\fitmath{.987\linewidth}{\psi_F\big(n_K(u_t y_0-t y_0^2/2)\big)
                     =\psi_F(-n_K t y_0^2/2).}
\end{equation*}
Indeed \(2y_0\) belongs to the scalar midpoint and
\(\psi_F(2u_t y_0)=\psi_F(2t y_0^2)=1\).
The ratio of the two variations is one since
\(e_{2,K/F}(y)\equiv\binom{n_K}2 y_0^2\) modulo order \(>h\)
and \(\binom{n_K}2+n_K/2=n_K^2/2\) is even. This proves independence
of the scalar offsets in every occurrence of \eqref{calc:34}, including the
one at \(c+q\).

For the dominating scalar \(q\), substitute \eqref{calc:34} into its extra
multiplier in \eqref{calc:25}. It becomes \(G_F(q,u_q)^{-8}\).
The joint row has \(y=-v_0/z\) with leading ground value
\(y_0=-v_0/q\), and \(v(y)\ge h/2\). The relative traces to \(D,H\)
belong to their ordinary groups since both inputs are strictly
shallower. The ground trace belongs to the scalar midpoint since
the leading trace is \(8y_0\). The joint variation is therefore
\begin{equation*}
\fitmath{.987\linewidth}{\psi_D\big(\beta e_{2,E/D}(y)\big)
 \psi_H\big(c e_{2,E/H}(y)\big)
 \psi_F\big(q e_{2,E/F}(y)\big).}
\end{equation*}
The first two phases are one by strict depth separation. The last
one cancels the ground copies by the preceding argument with
degree eight. This proves full offset independence, also for
\(E=D\times D\).

In the notation of \eqref{calc:42}, polarization now gives \(S(J^\perp)\subset J\)
for the signed row list. The field diagonal of \(SM_a\) is
\(a_K\Phi'(a_K)\) with \(\Phi=P_K/f_K\), of positive grade by
\eqref{calc:108k}. A separate presentation of the scalar multiplier as
\(-4\) copies of the \(H\)-row amounts to cancelling it against
the corresponding four positive endpoint copies from \eqref{calc:34}.
Scalar probe diagonals contract by the usual cancellation of the
upper count \(n_K\), and the dominating scalar diagonal by the
count eight. The mixed gains are at least half the nonzero depth
gap, since each row has a unique deepest input on every component.
Thus the first two identities of \eqref{calc:42}, and the associated full
row Witt completion, apply with the actual permutation terms
\(V_D(g_D), V_H(g_H), V_E(1)\) retained. This argument proves
independence, without asserting the vanishing of the remaining
Witt class.
\end{proof}

\section{The derivative identity and the bound for small cores}\label{sec:group-D1.57}\runningguide{Part \thepart\quad\S\thesection\qquad The derivative identity and the bound for small cores}

We use the derivative of the norm to estimate the change of the
phase under a change of coefficient. The resulting bound permits
inversion when the quadratic core has small conductor.

\subsection{The derivative and its norm}

\begin{proposition}[The derivative identity for ramified quadratic tests]\label{calcs:D1.57}
For a quartic quadratic tower with odd \(s>6w\), every ramified quadratic core of Swan conductor \(b\ge4j+1\), and every scalar translate, has the full signed comparison. The derivative identity makes the complete stationary Witt class zero over the ground field, in both field and product cases of the tensor algebra.
\end{proposition}
\begin{proof}
Under \eqref{calc:108a}, use the Gaussian comparison and offset independence just proved. We work with the whole étale algebra \(E=D\otimes_F H\). The calculation uses the critical field \(K=F[\rho]\), \(R=P-XP'\), and weight \(\gamma=-9P'(\rho)/R'(\rho)\) of \eqref{calc:100f}, as verified in Step~5 of
Proposition~\ref{calcs:D1.55}, with \(P=N_D(X-\beta)\). Here \(n=N_D\beta\) and \(d_D\) denotes the discriminant square class.

We use \(d=c\) when there is no dominant scalar, and \(d=q+c\) when
the scalar \(q\) is dominant. Write
\begin{equation*}
\fitmath{.987\linewidth}{p=\Tr_H d,\quad v=N_H d,\quad
 Q(X)=X^2+pX+v,\quad
 B=v_F\beta,\quad C=v_F d,\quad P(-d)=h_0+h_1d .}
\end{equation*}
Thus \(B\ne C\). When \(q\) is dominant we have \(B>C\) and
\(C=v_F q\). Otherwise \(C\) is an odd half-integer. In the former
case the test argument is \(P(-d)\) after the fourth-power
identity \eqref{calc:86b}. In both cases the source correction is evaluated at
\(Q(\beta)\). By \eqref{calc:107p}--\eqref{calc:107q} choose any exact presentation
\begin{equation}\label{calc:109a}
\fitmath{.86\linewidth}{f(X)=g\prod_i(X+t_i)^{m_i},\qquad
                f(\beta)=Q(\beta),\qquad m_i=\pm1 .}
\end{equation}
No matching of values or derivatives at the critical field is
required. We use the same \(L,G\) as in \eqref{calc:107e}. Thus
\(v_FG+LB=2\min(B,C)\).

\proofstep{1}{Bounds for the critical-field reduction}\hypertarget{proofstep:3683996}{} 

We give a common elimination for the two depth orders and the
scalar translate. Take \(q=0\) when no scalar dominates, so
\(d=c+q\) throughout. Write \(p_c=\Tr_H c,\ v_c=N_H c\).
In the shifted computations of \eqref{calc:101b}--\eqref{calc:101o},
our \(p,v,C\) denote the quantities there called \(p',v',Q_*\).
All trace pairings in the eliminations are the raw ones.

\emph{The joint variable and the test binary.}
Let \(r=\Tr_{E/H}\), let \(\iota:H\longrightarrow E\) be the
inclusion and let \(\tau\) act on the \(H\)-factor by conjugation.
Put \(Z=\sum m_i z_i,\ Y=\beta Z\) for the source variables and
\[
 M=\beta\tau+d(\iota r-I),\quad M'=M+q\iota\tau r,\quad
 \lambda_0=h_1/h_0,\quad \sigma_0=1+q\lambda_0 .
\]
If \(h_1\ne0\) put \(a_* = q+1/\lambda_0\), so
\(P(-d)=h_1(c+a_*)\) and \(h_1a_*=h_0\sigma_0\).
When \(h_1=0\) use the ground factor \(h_0\) and omit the test
endpoint. By \eqref{calc:100e} and \eqref{calc:101f}, after the
ground completions the joint and test terms are
\[
 -\tfrac12\Tr_E(xM'x)+\Tr_E(x(Y+cz_H))
                 +a_*N_H z_H-\Tr_H(cz_H^2).
\]
In particular the endpoint still uses \(c\). The extra operator
in \(M'\) is the polar of \(q N_H(rx)\), as follows by taking
the second coefficient of the norm in the tower.

Set \(\mathcal K=rM^{-1}\iota=k_0\tau+k_1\bar d\), with the
last term acting by multiplication. These are the coefficients
of \(-P'(\xi)/R(\xi)=k_0+k_1\xi\) for \(\xi^2=v\), as in
\eqref{calc:99n}--\eqref{calc:99p}. We need the strict estimates
\[
 v_F(\xi k_0),\quad v_F(v k_1/2),\quad v_F(\xi\lambda_0)>0,
 \qquad v_F\bigl(\xi(k_0+p k_1/2-\lambda_0)\bigr)>j .
\]
The inequalities hold componentwise. For clarity, in the
normalization of \eqref{calc:99p}--\eqref{calc:99q} write
\(t=p/\xi\), and denote the quantities called \(d,C,F_0,w,y\)
there by \(D_*,L_*,F_*,W_*,y_*\) respectively.
Here \(D_*\) is a unit, \(y_*\) integral and \(L_*,F_*,W_*\)
have positive order by \(B\ne C\) and \(v_FE_i\ge iB\).
Also \(v_Ft\ge j/2\), even for the translate since \(2e\ge j\).
The denominator of \(\xi\lambda_0\) is \(h_0\) divided by the
dominant norm term and is a unit. The first three estimates
follow directly. Modulo terms of order strictly greater than
\(j\), the two expressions being compared reduce to
\[
 \frac{L_*}{D_*}\ \mp\
       t\left(\frac{F_*}{D_*}+\frac{L_*W_*}{D_*^2}\right)
\]
with the minus sign for the resolvent. Indeed every discarded
term with a factor \(4\) or \(t^2\) contains an additional
positive-order factor, including when \(y_*=1\).
The difference has a factor \(2t\) of order at least \(j\)
times a positive-order term. This proves the strict estimate.
In particular \(\sigma_0\) is a unit and \(v_F a_*<C\)
when the endpoint occurs.

For \(q\ne0\), completing the border with lower polar
\(L_{\rm aux}=q^{-1}\tau+\mathcal K\) gives
\[
 [-q_{M'}]=[-q_M(d)]+\lambda_F(\sigma_0)T_H
\]
by \eqref{calc:101h}--\eqref{calc:101i}. Indeed the determinant
ratio \((1+q k_0)^2-q^2v k_1^2\) is square, and the normalized
value at one is \(1+q(k_0+p k_1/2)\), congruent to
\(\sigma_0\) modulo \(\pp_F^{j+1}\). For \(q=0\) the correction
is zero. Write \(r(M')^{-1}\iota=k'_0\tau+k'_1\bar d\).
The transformed coefficients are those in \eqref{calc:101j},
unchanged for \(q=0\). The second binary has polar
\[
 B_*=(a_*+v_c k'_0)\tau-2c_*,
 \qquad c_*=c-\tfrac12 k'_1 c^2\bar d .
\]
Its class is \([a_*N_H]\). Indeed its determinant ratio to that
form is square by \(v_F c_*=v_F c\ge C>v_F a_*\).
For the scale, the difference of the value at one divided by
\(a_*\) from \(N_H(1-c/a_*)\) equals
\[
 \frac{v_c}{a_*}\left(k'_0+\frac{r_0 k'_1}{2}-\frac1{a_*}\right),
 \qquad r_0=p+q(p_c^2/v_c-4).
\]
For \(q=0\) the strict estimate above applies directly.
Otherwise write \(x_0=q k_0,\ y_0=q p k_1/2\).
Both \(q/a_*\) and \(q(k'_0+r_0k'_1/2)\) are congruent to
\(x_0/(1+x_0)+y_0/(1+x_0)^2\) modulo \(\pp_F^{j+1}\).
This follows from \eqref{calc:101j}, since \(v_F y_0>j/2\),
\(v_F(q^2v k_1^2)>2e\) and \(v_F((r_0-p)/q)\ge j\).
The displayed difference therefore has order \(>j\), as
\(v_F(v_c/a_*)>C\). This proves the norm assertion and
hence the binary isometry in both cases.

\emph{The remaining source polynomial.}
Use \(T=\iota_F\Tr_D-I\) on \(D\), with \(\iota_F\) the
ground inclusion, and \(A=-T^{-1}m_\beta\). Put
\[
 X=-(1-A^2/v)^{-1}AZ,\quad
 g_Y=d^{-1}\Tr_D X+v^{-1}\Tr_D AX,\quad
 h_Y=c(1+q\mathcal K\tau)^{-1}g_Y .
\]
Here \(M^{-1}Y=X/d+AX/v\), as one checks using \(TA=-m_\beta\)
and \(\tau(d^{-1})=d/v\). Thus \(g_Y=rM^{-1}Y\).
Completing first in \(x\), then in \(z_H\), adds to the
pure source terms exactly
\[
 \tfrac12\Tr_E(YM^{-1}Y)
 -\tfrac12\Tr_H(g_Y L_{\rm aux}^{-1}g_Y)
 -\tfrac12\Tr_H(h_Y B_*^{-1}h_Y).
\]
Omit the middle term when \(q=0\) and the last when \(h_1=0\).
The first minus sign follows from the inverse of the bordered
operator in \eqref{calc:101n}, the second from completing the
positive test binary. The first term is exactly
\eqref{calc:100h} with \(d\) in place of \(c\). Combining it
with the integral source polynomial in \eqref{calc:100e} gives
\eqref{calc:100i} under \eqref{calc:100f}. In fact the coefficient
of the signed sum square in the transferred matrix is
\[
 \rho+\rho^2(p+2\rho)/(v-\rho^2)=\rho Q(\rho)/(v-\rho^2).
\]

We verify that all other terms can be removed at once. In the
weights \(b_i^*/2\), \(b_i^*=\min(B,v_F t_i)\), regard the
retained source polynomial as one filtered block. The polar
and its inverse have normalized order at least zero.
Indeed \(A\) differs from multiplication by \(\beta\) by an
operator of order at least \(B+w/4\). The rank-one determinant
factor in \eqref{calc:100j} has leading term \(1\pm L\), a unit
since \(L\) is even. The correction to the diagonal inverse in
position \(i,k\) has order at least \(B-b_i^*-b_k^*\), hence
at least \(-(b_i^*+b_k^*)/2\). This also holds for the raw
adjoint. The triangular lift of \(e_{2,D/F}\) in Step~4 of
Proposition~\ref{calcs:D1.55} loses at most
\(\ell_D=(w-1)/4\) in both orientations. In the two series for
\eqref{calc:100h} the terms requiring that lift have orders at
least \(2B-C+j/2-\ell_D\) for \(B>C\), or
\(C+j/2-\ell_D\) for \(B<C\), since \(v_F p\ge C+j/2\).
The unhalved terms have order at least \(B\).
Thus the retained lift has normalized loss at most \(\ell_D\).

Before subtracting the weights, the lift of
\(t_i(\Tr_D z_i)^2\) has order at least \(v_F t_i+w/4\)
in both orientations. If \(q=0\), the test correction has
order at least \(2\max(B,C)-v_Fa_*+w/4\).
Indeed use the two ground coordinates
\(\Tr_D X,\Tr_D AX\) of \eqref{calc:100k}, with orders
\(x_*+w/4,x_*+B+w/4\), respectively, as lower bounds,
where \(x_*=\max(B,2C-B)\). The corresponding adjoints
lose the trace gain \(w/4\). The factors \(p/v,1/v\) in
the norm give the bound since
\(\min(x_*,x_*+B-C)=\max(B,C)\).

For \(q\ne0\) the auxiliary and test corrections have respective
lower bounds \(2B-C+w/4\) and \(2B-v_Fa_*+w/4\) in both
orientations. Use the integral basis \(1,d/q\) of
the order \(\OO_F[d/q]\). The two coordinate maps of \(g_Y\)
have order at least \(B-C+w/4\), their adjoints at least
\(B-C\). For \(h_Y\) both bounds increase by \(C\), since
\(c=q(d/q-1)\) and \((1+q\mathcal K\tau)^{-1}\) preserves this
order. The inverse binary polynomials in \eqref{calc:101n}
have coefficient orders at least \(C,-v_F a_*\), respectively,
by the strict resolvent estimates. Using one forward map and
one adjoint proves the bounds without inverting the trace
pairing on the order. All omitted lifts thus have normalized
order at least \(w/4>\ell_D\). The iteration of
\eqref{calc:85i} applies with surplus at least \(1/4\).

\emph{The reference classes.}
For an upper source argument of sign \(m_i\), divide the polar
matrix on the four ground variables by \(t_i\). Its inverse is
\[
 (m_i I-\mathbf1\mathbf1^{\mathsf T})^{-1}
    =m_i I+\mathbf1\mathbf1^{\mathsf T}/(1-4m_i).
\]
Its Schur coefficient multiplying \(t_i(\Tr_D z_i)^2\)
is \(-\tfrac12(m_i+1/(1-4m_i))\), integral for either sign.
The same perturbation bound applied to the pure upper reference
removes this square. By \eqref{calc:100l} the ground block
therefore contributes \(-m_i V_D(t_i)\) after adjoining the
reference \(m_i t_i e_{2,D/F}\). Subtract that reference in
the transferred matrix. Since \(V_D(t)=\langle t\rangle T_D\)
and \(I^3(F)=0\), the source constants combine as
\[
 (1+\textstyle\sum m_i)T_D - V_D(g)
       -\sum_{\rm upper}m_i V_D(t_i)=L T_D-\lambda_F(G)T_D .
\]
For the test the identical accounting with \(h_1a_*=h_0\sigma_0\)
gives \(-\lambda_F(h_0\sigma_0)T_H\), also when the endpoint
is absent. The border correction \(+\lambda_F(\sigma_0)T_H\)
leaves \(-\lambda_F(h_0)T_H\). Neither the full \(L T_D\) nor
the unit part of \(G\) has been discarded.

In particular keep the full expression of \eqref{calc:100m} or \eqref{calc:101o}, before
any simplification using unramified \(d_D\):
\begin{equation}\label{calc:109b}
\fitmath{.86\linewidth}{\begin{aligned}
 [U]={}&[-q_M(d)]+\Tr_{K/F}
           \bigl(\langle\gamma/2\rangle\mathcal D_K\bigr)
          -V_E+L T_D-\lambda_F(G)T_D-\lambda_F(h_0)T_H,\\
 \mathcal D_K={}&
 \left[\diag\bigl(m_i(\rho+t_i)\bigr)
                  +b\,mm^{\mathsf T}\right]
                  -\sum_{\rm upper}m_i\langle t_i\rangle ,
 \qquad b=\frac{\rho Q(\rho)}{v-\rho^2}.
 \end{aligned}}
\end{equation}
Here \(q_M(d)=\Tr_D(\beta N_{E/D})+ \Tr_H(d\,e_{2,E/H})\). The split reference is
\begin{equation*}
\fitmath{.987\linewidth}{q_{\rm sp}(x,y)=\Tr_D(\beta xy)+e_{2,D}(x)+v e_{2,D}(y),
 \qquad q_{\rm diag}=\langle1,v\rangle[e_{2,D}] .}
\end{equation*}
For the split reference one may choose any two distinct ground entries with product \(v\) and then rescale as in \eqref{calc:101r}, since the transferred class belongs to \(I^2\). The fixed-norm identity, in both cases just checked, is
\begin{equation}\label{calc:109c}
\fitmath{.86\linewidth}{c_F([q_M(d)]-[q_{\rm sp}])=
             \kappa_H(d_Dh_0)
      \begin{cases}
        1,& B<C,\\
        (-3,v)_F,&B>C .
      \end{cases}}
\end{equation}
To see this directly write \(\xi^2=v\) in the quadratic
\'etale algebra \(J\). In the coordinates \(x=u_0+d u_1\)
use \(u_0+(p-\xi)u_1\) for the transferred form of \eqref{calc:99c}.
The first three moments of \(p-\xi\) against
\(\mu_p=(p+2\xi)/(2\xi)\) are \(2,p,2v\), and against
\(\xi\mu_p\) they are \(p,p^2-2v,p^3-3pv\).
These are precisely the coefficients for
\(\tfrac12\Tr_D(\beta x^2)\) in the transferred coordinate
and for \(e_{2,D/F}\), respectively. Put
\(D_0=n-E_2v-3v^2,\ L_0=E_1v\).
Then \(v_FD_0=4\min(B,C)\) and
\(v_F(L_0\xi/D_0)\ge B+3C-4\min(B,C)+w/4>0\).
Choose \(A_0/D_0\) principal with \(A_0+vL_0^2/A_0=D_0\)
by Hensel's lemma. Hence
\[
 R(\xi)=A_0(1+L_0\xi/A_0)^2,\quad
 S_p=D_0-L_0p=A_0 N_H(1-L_0d/A_0),\quad
 h_0=S_p-v(p^2-4v).
\]
The norm of \(R(\xi)\) is square, so both transferred forms
belong to \(I^2(F)\). For a split reference with distinct
entries the norm of \(\mu_p/\mu_{p'}\) has square class
\(p^2-4v\). Projection in \eqref{calc:99d} therefore gives
\(\kappa_H(d_D A_0)=\kappa_H(d_D S_p)\), including ramified
\(d_D\) and split \(J\). If \(q=0\), \eqref{calc:99h} applies
at the last norm grade. If \(q\ne0\), then
\[
 v_F((p^2-4v)/v)=j+2(v_F c-C)>j
\]
since the discriminant is unchanged by translation.
Now \(v^2/S_p\) is a unit, so \(h_0/S_p\) is a norm.
In this case \(v_Fv=2C\) is even and \((-3,v)_F=1\).
At odd norm valuation this symbol is
\((-1)^{[k_F:\mathbf F_2]}\), giving \eqref{calc:109c}.

\proofstep{2}{The critical comparison for an arbitrary presentation}\hypertarget{proofstep:3688105}{} 

The two orientations admit a common notation. Let $l\in\mathbb Z$.
If $B<C$, set
\[
 (\varepsilon,H_1(X),J_1(X),G_1,L,W)
 =\bigl(1,f(X)/X^2,Q(X)/X^2,G,2+4l,1-v/\rho^2\bigr).
\]
If $B>C$, set
\[
 (\varepsilon,H_1(X),J_1(X),G_1,L,W)
 =\bigl(-1,f(X)/v,Q(X)/v,G/v,4l,1-\rho^2/v\bigr).
\] Then \(v_FG_1=-4l B\equiv l\bmod2\).
Write \(d_1=f/Q=H_1/J_1\) as a rational function. In particular
\(d_1(\beta)=1\). Denote its value at \(\rho\) by \(d_2\), and
write \(h=H_1(\rho)\), \(j_0=J_1(\rho)\).

For a rational function \(A\) define
\begin{equation*}
\fitmath{.987\linewidth}{D_\varepsilon A=A(\rho)+\varepsilon\rho A'(\rho),\qquad
 \chi_\varepsilon(A)=(\rho A(\rho),D_\varepsilon A)_K .}
\end{equation*}
The proof of \eqref{calc:107j} applies to either sign whenever the functions
have convergent Laurent expansions at the valuation of \(\rho\)
whose unique valuation-zero term has exponent divisible by four
and all other terms have positive valuation. In fact the two
multipliers \(1+m,1-m\) have the same parity and the same product
rule used in \eqref{calc:107j} holds for \(D_\varepsilon\). The modified derivative \(D_\varepsilon A\)
belongs to \(S^\times\) and \(\rho A'(\rho)/z\) belongs to \(S\).
These hypotheses hold for \(H_1,J_1,d_1^{\pm1}\). For \(J_1\)
the leading term is one and its other terms are of positive order
because \(B\ne C\). The expansion of its inverse is geometric.
Consequently
\begin{equation}\label{calc:109d}
\fitmath{.86\linewidth}{\begin{aligned}
 D_\varepsilon J_1&=W,\\
 \chi_\varepsilon(H_1)&=\chi_\varepsilon(J_1)\,
               \chi_\varepsilon(d_1)(j_0,d_2)_K,\\
 \chi_\varepsilon(d_1^{-1})&=\chi_\varepsilon(d_1)(d_2,-1)_K .
 \end{aligned}}
\end{equation}
The weighted derivative identities needed in the two columns are
\begin{equation}\label{calc:109e}
\fitmath{.86\linewidth}{(P'(\rho),D_+d_1)_K=1,\qquad
 (P'(\rho),D_-d_1^{-1})_K=1 .}
\end{equation}
In fact both columns use the same derivative square class:
\[
 D_-(d_1^{-1})=d_2^{-2}D_+d_1 .
\]
For the common class write \(d_1-1=PU\). After clearing the
linear denominators, divisibility by \(P\) follows from
\(f(\beta)=Q(\beta)\). All remaining denominator roots have
valuation different from \(B\), since the two roots of \(Q\)
have valuation \(C\) and the linear factors are ground factors.
Thus \(U\) has a convergent Laurent expansion at this radius.
The Gauss valuation of \(d_1\) is zero, so \(v_B(U)\ge-4B\).
With \(V=X^4U\) all terms of \(V\) are integral there.
As \(P(\rho)=\rho P'(\rho)\),
\[
 D_+d_1=1+\frac{P'(\rho)}{\rho^3z}
                      \,z(XV'-2V)(\rho).
\]
Here \(z\) is the uniformizer of Step~6 of
Proposition~\ref{calcs:D1.55}. The first factor belongs to
\(S=\OO_F[z^2]+2\OO_K\) as proved in \eqref{calc:107l}.
The second is in \(S\cap\pp_K\). Indeed every odd Laurent
exponent becomes even on multiplication by \(z\), and an even
exponent acquires a factor two before that multiplication.
Apply \eqref{calc:107i} to the two factors. The remaining factor
\(\rho^3 z\) is a ground scalar times a square, and the norm
of \(D_+d_1\) is square by \eqref{calc:107h}. This proves both
identities in \eqref{calc:109e}.

We use \(u_i\) as in \eqref{calc:107m} and define \(r_i=\varepsilon m_i\)
at lower shifts and \(r_i=-\varepsilon m_i\) at upper shifts.
Put \(\Sigma_r=\sum_i r_i\lambda_K(u_i)\), and use
\(\mathcal P_r,p_r\) as in \eqref{calc:107m}. Thus
\(\Sigma_r=\lambda_K(h/G_1)-\mathcal P_r .\)
The one-factor values of \(\chi_-\) interchange the two lines of
\eqref{calc:107k}. Indeed \(D_-(1+X/t)=1\), while \(D_-(1+t/X)=1+2t/\rho\).
The same affine and projection proof gives \((N_K(1+t/\rho),-1)_F\)
in the latter case. The monomial \(G_1X^{4l}\) has derivative
coefficient \(1+4\varepsilon l\). Hence the analogue of the final
expansion in \eqref{calc:107o} is
\begin{equation}\label{calc:109f}
\fitmath{.86\linewidth}{\chi_\varepsilon(H_1)
  =(N_K\rho,(1+4\varepsilon l)G_1)_F\,(N_K h,G_1)_F\,p_r .}
\end{equation}
Here a reciprocal changes each repeated-line exponent by the
same diagonal symbol as in \eqref{calc:107k}, so all actual occurrences are
counted.

The rank-one determinant separates the effect of \(f/Q\)
from the split comparison. For any \(f\) in \eqref{calc:109a},
\begin{equation}\label{calc:109g}
\fitmath{.86\linewidth}{b\left(1+b\frac{f'(\rho)}{f(\rho)}\right)
   =\rho\left(\frac{Q(\rho)}{v-\rho^2}\right)^2\,\Omega,\qquad
 \Omega=1+\rho\frac{d_1'(\rho)}{d_2}
     =\frac{D_+d_1}{d_2}
     =\frac{D_-d_1^{-1}}{d_2^{-1}} .}
\end{equation}
It follows by substitution of \(f=Q d_1\) and
\(1+b Q'(\rho)/Q(\rho)=Q(\rho)/(v-\rho^2)\).
In particular \(\Omega\) is a unit. As a check, the extra line in
the bordered matrix is \(\langle b\rangle-\langle\rho\Omega\rangle\).
The square in \eqref{calc:109g} is removed by an isometry over \(K\).

For \(B<C\), completing this border and subtracting the upper
reference lines gives
\begin{equation*}
\fitmath{.987\linewidth}{\mathcal D_K=
  \langle\rho\rangle\bigl(4l+\Sigma_r-
                 \lambda_K(j_0/W)-\lambda_K(\Omega)\bigr).}
\end{equation*}
For \(B>C\) the corresponding formula is
\begin{equation*}
\fitmath{.987\linewidth}{\mathcal D_K=
  \langle-\rho\rangle\bigl(-4l+\Sigma_r-
                 \lambda_K(j_0/W)+\lambda_K(\Omega)\bigr).}
\end{equation*}
Indeed \(b/\rho=-j_0/W\) in the first case and \(+j_0/W\)
in the second, and the actual upper reference subtraction is
the same as \eqref{calc:107m}. Under the common transfer
\(\mathcal T=\Tr_{K/F}\langle\gamma/2\rangle\),
the two split targets over \(K\) are those of \eqref{calc:100ab},
\begin{equation*}
\fitmath{.987\linewidth}{\mathcal T_+=-\lambda_K(W),\qquad
 \mathcal T_-=\langle v\rangle\lambda_K(W).}
\end{equation*}
Their transfers are \([q_{\rm sp}]\) and
\([q_{\rm sp}]-[q_{\rm diag}]\), respectively.

For completeness expand the difference
\(\mathcal T(\mathcal D_K-\mathcal T_\varepsilon)\).
The multiple of four transfers to zero. The pair term contributes
\(p_r\). The term \(\langle h\rangle\lambda_K(G_1)\) inside
the parentheses contributes
\((d_D n,G_1)_F(N_Kh,G_1)_F\) as in \eqref{calc:107n}.
The term \(-\langle j_0\rangle\lambda_K(W)\), combined with the
split target, contributes \(\chi_\varepsilon(J_1)\). Indeed its
two symbols are \((\rho j_0,W)_K\) and \((\rho j_0/v,W)_K\),
which agree with this prescription since \(N_KW\) is square
by \eqref{calc:107h}.

It remains to compute the derivative part. Write simply
\(\lambda=\lambda_K\). In the first orientation its inner class is
\begin{equation*}
\fitmath{.987\linewidth}{\lambda(h)-\lambda(j_0)-\lambda(\Omega)
        =\lambda(j_0)\lambda(d_2)
                     -\langle d_2\rangle\lambda(D_+d_1).}
\end{equation*}
In the second it is
\begin{equation*}
\fitmath{.987\linewidth}{\lambda(h)-\lambda(j_0)+\lambda(\Omega)
       =\lambda(j_0)\lambda(d_2)+2\lambda(d_2)
                     +\langle d_2\rangle\lambda(D_-d_1^{-1}).}
\end{equation*}
By \eqref{calc:107h} and \eqref{calc:109e}, the same weighted transfer as in \eqref{calc:107n}
gives the sign \((j_0,d_2)_K\chi_\varepsilon(d_1)\) in either case.
More explicitly, put \(D_*=D_+d_1\). The term
\(\langle 1/R'(\rho)\rangle\lambda(D_*)\) transfers to zero
by \eqref{calc:107h}. Extracting the remaining weight in
\(\langle\gamma\rho d_2/2\rangle\lambda(D_*)\) leaves the
\(I^2\)-symbol \((P'(\rho)\rho d_2,D_*)_K\). Ground weights
pair trivially by the square norm. By \eqref{calc:109e} this is
\(\chi_+(d_1)=\chi_-(d_1^{-1})\).
In the second formula the sign \((-1,d_2)_K\) of \(2\lambda(d_2)\)
exactly converts \(\chi_-(d_1^{-1})\) to \(\chi_-(d_1)\) by \eqref{calc:109d}.
The additional ground sign of \(\langle-\rho\rangle\) does not
affect a derivative term with square norm.

Thus the difference of the transfers belongs to \(I^2(F)\), and
its total sign is
\begin{equation*}
\fitmath{.987\linewidth}{(d_D n,G_1)_F(N_Kh,G_1)_F\,p_r\,\chi_\varepsilon(H_1)
     =(d_D,G_1)_F .}
\end{equation*}
The equality uses \eqref{calc:109f}, \(N_K\rho=-n/3\) and the cancellation
of \((-3,G_1)_F(-n/3,1+4\varepsilon l)_F\) as in \eqref{calc:107o}.
In particular the exact identity for the critical matrix is
\begin{equation}\label{calc:109h}
\fitmath{.86\linewidth}{{\mathcal T(\mathcal D_K)
   =[q_{\rm sp}]-\mathbf1_{B>C}[q_{\rm diag}]
                          +\lambda_F(G_1)T_D .
 }}
\end{equation}
This equality holds in \(W(F)\) with its actual transfer weight.

\proofstep{3}{The remaining ground signs}\hypertarget{proofstep:3695434}{} 

In the half-trace normalization the tensor product identity is
\begin{equation*}
\fitmath{.987\linewidth}{V_E=T_D T_H+2T_D
 \quad\text{in }W(F).}
\end{equation*}
Indeed \(Q_{E,1}=\langle2\rangle Q_{D,1}Q_{H,1}\).
Expanding \(Q_{D,1}=T_D+4Q_{F,1}\),
\(Q_{H,1}=T_H+2Q_{F,1}\), the term \(4T_H\) vanishes by
\(I^3(F)=0\), the unit weight on \(T_DT_H\) disappears for the
same reason, and the constant \(8Q_{F,1}\) cancels.
Also \(c_F(2T_D)=(-1,d_D)_F\).

For \(B<C\), \(L=2+4l,\ G_1=G\). Substitution of \eqref{calc:109h} in \eqref{calc:109b}
cancels \(2T_D\) and the entire source ground term. The two
remaining constants have product of signs
\(\kappa_H(d_Dh_0)\), exactly the first orientation of \eqref{calc:109c}.

For \(B>C\), \(L=4l,\ G_1=G/v\). The extra signs relative to that
same test character are
\begin{equation*}
\fitmath{.987\linewidth}{c_F(q_{\rm diag})\,(-1,d_D)_F\,(v,d_D)_F
   =(-v,-3d_D)_F\,(-1,d_D)_F\,(v,d_D)_F
   =(-3,v)_F .}
\end{equation*}
Here \(q_{\rm diag}\) is the product of the two even-rank classes
of signed determinants \(-v\) and \(-3d_D\). The identity uses
\((-3,-1)_F=1\). This gives exactly the second orientation of
\eqref{calc:109c}, also for the dominant scalar where the sign equals one.
Hence \eqref{calc:109b} is zero in \(W(F)\), and the signed ratio is
\begin{equation}\label{calc:109i}
\fitmath{.86\linewidth}{{\mathcal R_F=1 .}}
\end{equation}
This proves the signed comparison for every test of \eqref{calc:108a}, including all translates, in both the field and product cases. Together with Proposition~\ref{calcs:D1.50} under
\eqref{calc:102b} this gives the comparison for every totally
ramified quartic defining field in that range.

\emph{The formal identity at smaller depths.}
For any totally ramified quartic \(D/F\), replace the integrals
in \eqref{calc:108b} by their Gaussians and evaluate the two corrections by \eqref{calc:34}
on exact presentations \eqref{calc:108f}, including their
ground determinants. The resulting identity \eqref{calc:109i}
needs only odd intrinsic grades for \(\beta,c\), the stated depth
order and \eqref{calc:32}. Indeed take \(a\in F^\times\) of large
positive valuation. Multiply every coefficient, including every
scalar shift, by \(a^{-2}\), and every offset by \(a^{-1}\).
For \(A=v_Fa\) the grades \(s,b,h\) become \(s+8A,b+4A,h+2A\),
respectively, omitting absent terms. The midpoint lattices of
\eqref{calc:32} become \(aJ\), so the offset laws persist and
substitution \(x\mapsto ax\) preserves each normalized Gaussian.
In particular the one-field prescription \eqref{calc:107c} is a
continuous character at the original odd grade. Indeed fix \(a\)
with \(s+8A>6w\). The character of
Proposition~\ref{calcs:D1.55} for the scaled source offset exists
by the realization following \eqref{calc:107b}. Its values at
\(\beta+t\) and \(a^{-2}(\beta+t)\) coincide because its ground
restriction is \(\Delta_D\). For the zero shift the same argument
uses the standard factor. The latter value is the unscaled
prescription by the substitution, also at nonpositive scalar
heights. This uses a single character for all \(t\).
Writing \(d_K=[E:K]\) for the rank over \(K\), the exact presentation
on that input now has ground factor
\[
 g_K a^{-2(d_K-\sum_i m_{Ki})}.
\]
The new factor differs by a ground square and has the same
quadratic determinant value. Relative depths, the two
branches of \eqref{calc:34} and the eight scalar copies are preserved.

The rescaled grades meet \eqref{calc:108a}. For the quadratic
input of new Swan \(b'\) one can prescribe the ordinary character
at \(a^{-2}c\) on grade \(\lfloor(b'-j)/2\rfloor+1\) and extend.
It differs from its conjugate already on grade \((b'+1)/2\):
the coefficient difference has grade \(-b'+j\), and
\((b'+1)/2-b'+j\le-j\). Thus a genuine quadratic input exists
for the endpoint comparison. The quartic prescription is
\eqref{calc:107c}. In a quadratic tower use the comparison just
proved. If \(D\) has no quadratic intermediate, use the independent
high-conductor comparison of Proposition~\ref{calcs:D1.49},
taking \(s+8A>320(e+1)\).

Here is the Gaussian reduction in the latter case, without the
tower estimate \eqref{calc:108c}. For each target field \(M\) in
the scaled list put \(r_M=e(M/F)\) and
\(\alpha_M=(\delta_{M/F}-r_M+1)/r_M\), with \(\delta\) the
different exponent. Increase \(A\) so every nonzero scalar
probe has positive height and every target depth \(t'\) exceeds
\(6\alpha_M\). This is possible for the fixed finite list.
The scaled coefficient has order \(-t'\) in ground units.
Use the ordinary and residual grades
\[
 I_M=\lfloor r_M t'/2\rfloor+1,\qquad
 L_M=\lceil r_M t'/2\rceil-r_M\alpha_M .
\]
Their sum is \(r_M t'+1-r_M\alpha_M\). On grade \(I_M\) the
trace to every input reaches its strict upper half and all higher
norm terms have order \(>t'\). The conductor ideal of the trace character is
\(\pp_M^{1-r_M\alpha_M}\), so multiplication by units of
grade \(I_M\) localizes the Tate sum on \(1+\pp_M^{L_M}\).
There \(X=L_M/r_M>t'/3\). For an input
\(K\subset M\), the trace has order at least
\(X+\alpha_M-\alpha_K\ge t'/2-\alpha_K\), reaching the
refinement of \eqref{calc:107b}. The second norm term has
order at least \(2X>t'/2\), and cubic terms have order \(>t'\).
Hence the calculation of \eqref{calc:108e} gives the same
Gaussian, including the scalar midpoint. Its polar annihilator
of grade \(I_M\) is precisely grade \(L_M\).

In both cases offset independence from \eqref{calc:108f}
onwards in the proof of Lemma~\ref{calcs:D1.56} permits the
specified rescaled offsets, including independent representatives
at repeated shifts. That argument uses the trace ideal of each
input, the valuation-basis different formula and the Cartesian
product of the embedding sets, all valid without an intermediate
field. This proves the formal identity. The evaluation of an
actual Tate integral at the original grades still requires its
own support and phase calculation.
\end{proof}

\begin{lemma}[The derivative norm law for unramified quadratic tests]\label{calcs:D1.58}
The formal Gaussian correction satisfies the unramified quadratic norm law for every totally ramified quartic of odd coefficient grade in mixed characteristic. Whenever this correction is realized by the scalar construction, the compact endpoint identity gives all unramified quadratic induction test factors with their full signs.
\end{lemma}
\begin{proof}
\proofstep{1}{Norm law for the formal Gaussian character}\hypertarget{proofstep:3697583}{}  In \eqref{calc:110a} the assertion for the formal Gaussian character of \eqref{calc:107c} applies to all totally ramified quartics of odd coefficient grade in mixed characteristic. Neither a quadratic intermediate nor \(s>6w\) is needed for that assertion. The proof below uses these restrictions only to realize the formal offsets from the original compact labels in \eqref{calc:110b}. Instead, whenever the ground refinement on the additive field is \(\psi_D(\beta x^2/2-u_Dx)\), its extension with the same offset satisfies \eqref{calc:110b} identically by trace and norm. It is trivial on grade \(m\) because the trace reaches grade \(m\) and \(2m>s\). For \eqref{calc:144a} and Proposition~\ref{calcs:D5.6}, \eqref{calc:144m} supplies exactly this refinement after removing the cubic. The scalar denominator in \eqref{calc:110c} has fourth power one, including the possible residue phase when \(k+e\) is even, since the absolute trace of one in the quadratic residue extension is zero.

Here are details checking the applicability of the subsequent reduction. In the joint form of \eqref{calc:110d} there is no test endpoint to eliminate. The inverse \eqref{calc:100g} gives the coefficient of the square of the signed sum as
\(\rho+\rho^2(p+2\rho)/(v-\rho^2)=\rho Q_c(\rho)/(v-\rho^2).\)
It is \(\rho\) or \(-\rho\) up to strictly positive relative order since \(v_F p\ge C\) and \(B\ne C\). Thus the inverse bound in \eqref{calc:100j} holds by evenness of the lower count. In the lift estimates of \eqref{calc:100h} take the trace gain of \(p\) beyond \(C\) to be zero. With \(\ell=(w-1)/4\) as in \eqref{calc:107g}, the terms requiring the second-minor lift still have order at least \(2B-C-\ell\) when \(B>C\), or \(C-\ell\) when \(B<C\), both \(>B-\ell\). This is enough for the trace-square removal. The mixed lattice entries in \eqref{calc:42} have positive gain from \(B\ne C\) and the distinct source and scalar orders in each ground endpoint. The source variation uses \eqref{calc:107f} for \(Q_c/f\). In \eqref{eq:calculation-75} the two conjugate increments are combined over \(F\) by \eqref{calc:110b}, retaining their norm term, so the ordered trace cancellation in \eqref{calc:10} is unchanged.

For \eqref{calc:109h} the two split targets can be read off from the binary matrix with entries \(1,-\rho,-\rho,v\) in \eqref{calc:100f}. Diagonalizing gives \(\langle1,v-\rho^2\rangle\), hence \(-\lambda(W)\) for \(B<C\), and subtracting \(\langle1,v\rangle\) gives \(\langle v\rangle\lambda(W)\) for \(B>C\). In \eqref{calc:109g} the determinant correction is \(Q_c(\rho)\Omega/(v-\rho^2)\). This checks the border signs in both cases. The second orientation contributes the \(2\lambda(d_2)\) term in \eqref{calc:109h}, cancelling precisely the sign of inversion in \eqref{calc:109d}. The remaining symbol after \eqref{calc:109f} is \((d_D,G_1)_F\), since \(N_K\rho=-n/3\) and \(1+4\varepsilon l\) has the class of \((-3)^l\). Thus the full transfer identity applies without any lower bound on the trace gain. The fixed-norm formula before \eqref{calc:99e} gives \eqref{calc:110e}. The constants in \eqref{calc:110d} remove \(\kappa_H(d_D)\), and \((-3,v)_F=1\) since \(v_Fv\) is even. This leaves the valuation sign in \eqref{calc:110a}. This verifies the formal extension and the sign, separately from the compact rank-four by unramified quadratic integral.

Let \(D/F\) be a totally ramified quartic with an intermediate quadratic field, \(s>6w\) odd. We use \eqref{calc:107a} both over \(F\) and over the unramified quadratic extension \(H\). Write \(E=DH\) and set
\(\widetilde\Lambda(x)=(-1)^{v_E x}\Lambda(N_{E/D}x).\)
The extension \(E/H\) is again a totally ramified quartic with a
quadratic intermediate field and with unchanged wild different
\(w\). We use \(\psi_H=\psi_F\Tr_{H/F}\). If \(\mu_D\)
and \(\widetilde\mu_E\) are the total corrections for the two
compact labels at \(\beta\), then
\begin{equation}\label{calc:110a}
\fitmath{.86\linewidth}{{\qquad
 \widetilde\mu_E(x)=(-1)^{v_E x}\,\mu_D(N_{E/D}x),
                     \qquad x\in E^\times .
 \qquad}}
\end{equation}
Thus the corrected inducing line over \(H\) is the pullback of
the original corrected line. This includes probes \(c\in H\) of
arbitrary leading residue and either height parity.

\proofstep{2}{Reduction to actual endpoints}\hypertarget{proofstep:3701925}{} 

The two sides agree on \(H^\times\) by restriction of the
permutation discriminant under unramified extension, since the
valuation sign there is one. By \eqref{calc:107q} it suffices to treat
\(\beta+c\), \(c\in H\). In view of continuity one may take
\(c\in H^\times\setminus F^\times\), since this is dense in \(H\)
and \(\beta+c\) never vanishes. In particular a ground leading
residue is allowed.

The unramified lift of the compact label is ordinary at \(\beta\)
on \(U_E^m\). On \(v_E x\ge m-w\) its refinement is exactly
\begin{equation}\label{calc:110b}
\fitmath{.86\linewidth}{\widetilde Q(x)=Q(\Tr_{E/D}x)
                             \psi_D(-\beta N_{E/D}x) .}
\end{equation}
Indeed the proof of \eqref{calc:17} needs only \(2(m-w)\ge m\) and
\(3(m-w)-s\ge1-w\). Substituting \eqref{calc:107b} in \eqref{calc:110b}, the identity
\((\Tr x)^2-2N x=\Tr(x^2)\)
gives \(\widetilde Q(x)=\psi_E(\beta x^2/2-u_Dx)\) with the very same embedded offset. This also transfers the full ordinary condition. Consequently \eqref{calc:107c} applies to the lifted label at every endpoint, even at nonpositive heights.

Set \(p=\Tr_H c,\ v=N_H c,\ Q_c(X)=X^2+pX+v\),
\(B=v_F\beta,\ C=v_F c\). Then \(C\in\mathbf Z\) and \(B\ne C\).
Choose an exact expansion \(f\) as in \eqref{calc:109a} with \(Q=Q_c\).
The induction
constant is \(\lambda_{E/H}=\lambda_{E/F}\), since
\(\lambda_{H/F}^4=1\).

The scalar denominator in \eqref{calc:34} over \(H\) is one, including its
actual affine midpoint. In fact for an arbitrary allowed offset
\(u_c\) at \(c\) one has
\begin{equation}\label{calc:110c}
\fitmath{.86\linewidth}{G_H(c,u_c)^4=1 .}
\end{equation}
The homogeneous factor has fourth power one because its ground
rank is two. For the phase put \(k=-v_F c\), with no sign restriction. The ordinary ideal is
\(\pp_H^{\lfloor k/2\rfloor+1}\). Its characteristic
refinement from \eqref{calc:32} is trivial on \(\pp_H^R\) with
\(R=\lceil(k+e+1)/2\rceil\), so \(v_H u_c\ge1-R\).
The exponent \(-2u_c^2/c\) has valuation at least one if \(k+e\)
is odd. If \(k+e=2a\), write
\(u_c=\varpi_F^{-a}u_0,\ c=\varpi_F^{-k}c_0,\  2=\varpi_F^e b_0\).
Represent the nontrivial residue character of \(\psi_H\) by
\((-1)^{\Tr_{k_H/\mathbf F_2}(\sigma\,\cdot)}\).
At \(x=\varpi_F^a y\), which belongs to the ordinary ideal
since \(e\ge1\), the midpoint identity says
\begin{equation*}
\fitmath{.987\linewidth}{(\sigma\bar u_0)^2
                         =\sigma\bar c_0/\bar b_0 .}
\end{equation*}
The residue exponent of \(\psi_H(-2u_c^2/c)\) is therefore the
absolute trace of \(1\), zero because \([k_H:\mathbf F_2]\) is even.
This proves \eqref{calc:110c}.

\proofstep{3}{Endpoint-character ratio and Witt transfer}\hypertarget{proofstep:3704684}{} 

Consider the ratio
\(\widetilde\mu_E(\beta+c)/\mu_D(Q_c(\beta))\). Its input list
consists of the independent \(D\) and \(H\) offsets, the \(E\)-row
at \(\beta+c\), and the inverse source rows from \(f\), including
the four ground rows for each upper occurrence. There are no
test endpoints. The \(H\)-input is the ordinary scalar input
over \(H\), and remains present. It is independent of the choice
of \(u_c\) by the individual scalar prescription over \(H\).
For the source offset use \eqref{calc:110b} and multiply its variation by
those from the ground factors using \eqref{eq:calculation-73}--\eqref{calc:10} and
\eqref{calc:107f}. The required Taylor congruences for
\(Q_c(X)/f(X)\) at \(\beta\) are exactly \eqref{calc:107f}, since this is
an exact identity there and \(Q_c\) has no root on the valuation
circle. The two conjugate \(H\)-shifts contribute their mixed
term by \eqref{calc:110b}. The ordered-pair proof \eqref{calc:10} applies without any
assumption about a common break, so the ratio is independent of
the \(D\)-offset as well.

For \eqref{calc:42} the \(H\) diagonal is \(c\Tr_D(1/(\beta+c))\).
It has positive valuation since each term is small if \(B<C\),
and the trace has leading term four with positive-order error
if \(B>C\). The \(D\) diagonal follows from \eqref{calc:107f}, and the scalar
diagonals and mixed gains are as in \eqref{calc:107g}. The polynomial
is therefore \eqref{calc:100e} with every test endpoint term absent. The
joint Hessian remains \(-q_M(c)\). Using the same estimates as
\eqref{calc:109b} but omitting the test Schur step gives
\begin{equation}\label{calc:110d}
\fitmath{.86\linewidth}{[U]=[-q_M(c)]+\Tr_{K/F}
       \bigl(\langle\gamma/2\rangle\mathcal D_K\bigr)
                 -V_E+L T_D-\lambda_F(G)T_D .}
\end{equation}
In particular no upper linearization of \(P(-c)\) is used.
Such a linearization could have the same depth as \(c\) for an
unramified field.

For the fixed-norm variation stop at the exact specialization
before replacing the specialization by a norm coefficient.
With \(E_i=e_{i,D}(\beta)\), put
\(S_p=n-E_2v-3v^2-E_1vp .\)
Since \(v_F p\ge C\) and \(B\ne C\), its unique leading term is
\(n\) or \(-3v^2\). Thus \(v_F S_p=4\min(B,C)\).
The argument of \eqref{calc:99c}--\eqref{calc:99h}, including the quadratic étale case, applies in the auxiliary étale
algebra \(F[\eta]/(\eta^2-v)\). It uses only the square norm
\(N R(\eta)=(n-E_2v-3v^2)^2-4E_1^2v^3\), the nonzero discriminant
\(p^2-4v\) and the positive gap. In particular no lower bound
on the valuation of \(p/c\) is required. This gives
\begin{equation}\label{calc:110e}
\fitmath{.86\linewidth}{c_F([q_M(c)]-[q_{\rm sp}])
   = (p^2-4v,d_D S_p)_F
   = \kappa_H(d_D)\,(-1)^{4\min(B,C)} .}
\end{equation}
The last equality uses the unramified quadratic character.
The square-norm assertion follows as in \eqref{calc:109c} since
\(v(E_1 v\eta/(n-E_2v-3v^2))>0\).
All statements also apply if \(p=0\).

The proof of \eqref{calc:109h} needs only the separated valuations for \(Q_c\)
and the exact equality \(f(\beta)=Q_c(\beta)\), so it applies
unchanged. In \eqref{calc:110d} the ground signs cancel as in \eqref{calc:109i}, leaving
\(\kappa_H(d_D)\) in either orientation. Indeed the additional
test-leading sign \((-3,v)_F\) is one because \(v_F v=2C\)
is even. Together with \eqref{calc:110e}, this proves
\begin{equation*}
\fitmath{.987\linewidth}{\frac{\widetilde\mu_E(\beta+c)}
                       {\mu_D(Q_c(\beta))}
           =(-1)^{4\min(B,C)}=(-1)^{v_E(\beta+c)} .}
\end{equation*}
This is \eqref{calc:110a}. The compact unramified quadratic endpoint comparison
following \eqref{calc:17} depends only on the ordinary odd quartic type. It
therefore identifies all rank-two factors induced from \(H\) with
the arithmetic ones by \eqref{calc:110a}, as in that comparison.
\end{proof}

\subsection{Small quadratic cores and inversion}

\begin{proposition}[Small quadratic cores for quartic quadratic towers]\label{calcs:D1.59}
For a totally ramified quartic quadratic tower with odd \(s>6w\), every locally matched half-integral quadratic core of odd Swan conductor \(b\) with \(3b\le s\) has matching factors after every scalar translate. Combined with the common-field comparison, this supplies the remaining small-core tests without requiring an unramified source discriminant.
Consequently, for every totally ramified quartic defining field
over a dyadic field, all rank-one and rank-two tests agree when
\(s\) is odd, \(s>6w\) and \(s\ge24e-3\).
\end{proposition}
\begin{proof}
Let \(F\subset R\subset D\) be a totally ramified quadratic tower over a finite extension of \(\mathbf Q_2\). Denote the two quadratic breaks by \(i,l\), so that
\(w=v_D(\mathfrak D_{D/F})-3=2i+l\). Let \(s>6w\) be odd. We use the source scalar comparison \eqref{calc:107a} with \(\mu_D=\theta/\Lambda\) trivial on \(U_D^{2w+1}\) and equal to \(\Delta_D\) on \(F^\times\). In particular the source discriminant \(d_D\) may be ramified.

\proofstep{1}{Quadratic cores with \(3b\le s\) and their translates}\hypertarget{proofstep:3709520}{} 

For any locally matched half-integral core \(T_0,\tau_0\) of odd Swan \(b=2t\) with \(3b\le s\), every scalar translate matches. Put \(d=s/4,\ k=\max(d,h)\), where \(h\) is the scalar height, \(z=\beta+q\) for its ordinary coefficient \(q\), and \(\nu=\theta(\chi\circ N_D)\). We use \(q=0\) for the tame or unramified scalar. The relative formula when \(2t>k\), with \(n\) the determinant of the compact quadratic coefficient and \(\Omega=\det T_0\), is
\begin{equation}\label{calc:110f}
\fitmath{.86\linewidth}{\frac{w_F(Y\chi T_0)}{w_F(Y\chi)w_F(Y\chi\Omega)}
 =\frac{w_F(\Pi\chi\times\tau_0)}{w_F(\Pi\chi)w_F(\Pi\chi\Omega)}
 =\psi_F\bigl(n\Tr_D(z^{-1})\bigr).}
\end{equation}
We first verify the two-scalar factorization for \(2t\le k\),
including equality. The argument works for any totally ramified
dyadic quartic presentation with \(k\) above the last permutation
break and \(Y\chi\) irreducible of slope \(k\). In particular it
does not need the bound \(s>6w\) once these conditions hold.
The compact relative phase of \eqref{calc:19} is one, since
\(v_F(n\Tr_D(z^{-1}))\ge k-2t+w/4>0\).

For the arithmetic quotient let \(L\) be the normal closure,
\(G=\Gal(L/F)\), \(J=\Gal(L/D)\), and write
\(\Psi=\varphi_{L/D}\circ\psi_{L/F}\) for upper reindexing
on restriction to \(D\). Its slope away from jumps is
\[
 \frac{[G^0:G^u]}{[J^0:J\cap G^u]}
      =\frac{4}{[G^u:J\cap G^u]} \qquad (u>0).
\]
Here \(G^0\) is transitive, and the lower groups on \(J\)
are intersections. The denominator on the right is an orbit
size. It decreases from four on a positive initial interval
to one strictly before \(k\). Thus \(\Psi\) is convex,
\(\Psi(0)=0\), and \(\Psi\) is not affine on \([0,k]\).
In particular \(2\Psi(t)\le 2\Psi(k/2)<\Psi(k)\).
The inducing character \(\nu\) has break \(\Psi(k)\):
above the last permutation break the upper groups on the
ground field lie in the normal core of \(W_D\), and the
four conjugate lines have the same final break there.
The restricted test has breaks at most \(\Psi(t)\).
Induction in virtual dimension zero and determinant-relative
stability over \(D\) for \(T_{0,D}-1-\det T_{0,D}\) now
give one. Thus even at \(2t=k\) we use stability only at a
strict inequality. It remains to restore the two matched
scalar factors.

The compact proof of \eqref{calc:19}, including the boundary \(2d=3t\), uses the period-four ordinary law and the resultant and applies unchanged. We give the arithmetic verification without a single-break condition. When \(2t>k\),
\(t>s/8>3w/4>i,\qquad 2t-i>3w/2-i>l=w-2i.\)
The restricted depths are therefore \(2t-i\) and \(4t-w\). Induction in virtual dimension zero identifies the arithmetic quotient with the twist of
\(T_{0,D}-1-\det T_{0,D}\) by \(\nu\) over \(D\).
Its high scalar inequality is strict:
\(2(4k-w)-3(4t-w)=8k-12t+w>0 .\)
Here \(\nu\) has Swan \(4k-w\), ordinary at \(z\) on grade \(m=\lceil2k\rceil\). At the upper scalar midpoint the ground norm trace has grade \(>h/2\) by the different, and the degree-two term has grade \(>h\) since the four conjugates agree to leading order and \(\binom42\) is even.

Use the normalizers of \eqref{calc:19}, so that
\(\psi_D(a_D\,\cdot)\) has conductor \(\pp_D\), where
\(\psi_D=\psi_F\Tr_D\) and \(v_D a_D=-w\).
The two quadratic restriction estimates in
Lemma~\ref{calcs:D1.4}, applied successively to \(R/F\) and
\(D/R\), give
\begin{equation}\label{calc:110g}
\fitmath{.86\linewidth}{v_D(a_D^2 A_{T_{0,D}}-A_{T_0})
       \ \ge\ \min(-6t-2i,\,-6t-i-l).}
\end{equation}
The first error doubles the grade \(-3t-i\). The second grade is
\(-3(2t-i)-l\) plus \(-4i\) from squaring the first normalizer
in \(D\).

We justify the use of the same coefficients through both
restrictions, including for a primitive test. In a common finite
quotient after unramified normalization, take the fixed field of
a Sylow two-subgroup, including the normal closure of \(D\) in
the quotient. This is a tame base change of odd degree. Its
composita with \(R,D\) have the same odd degree over the respective
fields, hence give Sylow subgroups there as well. The two
quadratic steps remain totally ramified. All their breaks and
the relevant depths scale by the common tame ramification index.
The normalizing elements can be kept since the trace of a tame
extension preserves additive conductor of grade one.
Over this base the restriction calculation applies also to
reducible restrictions.

In the original valuations, descending a high scalar coefficient
of depth bound \(u\) costs an error of order at least \(-3u/2\)
by the descent in Lemma~\ref{calcs:D1.4}. At a quadratic step
of break \(j_0\le u\) the lower error therefore has upper grade
at least \(-3u\), and the upper error after the squared normalizer
has grade at least
\[
 -3(2u-j_0)/2-2j_0=-3u-j_0/2\ge-3u-j_0 .
\]
Thus the estimate survives descent at each step, with the
same intermediate coefficient. This proves \eqref{calc:110g}.
Both bounds are strictly greater than \(-6t-w\), so multiplication by a true inverse coefficient of grade \(4k\ge6t\) kills both in the raw conductor \(\pp_D^{1-w}\). The rank-two scalar comparison gives \(v_F(A_{T_0}-n)\ge-3t/2\), and the same substitution is harmless since \(4k\ge6t\) and \(w\ge1\). If \(z'\) is the genuine raw coefficient at the actual midpoint of \(\nu\), comparison on grade \(m\) gives \(v_D(z'-z)\ge1-w-m\), whence
\(v_D(n((z')^{-1}-z^{-1}))\ge 1-w+8k-8t-m\ge1-w .\)
The last inequality uses \(t\le2k/3\) and \(m\le2k+1/2\). Trace transitivity proves \eqref{calc:110f}. Both scalar factors are already matched. In particular all primitive tests and translates agree when \(s\ge18e-3\), by the bound \(b\le6e-1\).

\proofstep{2}{Exhaustion of tests for a fixed quartic presentation}\hypertarget{proofstep:3712548}{} 

Now suppose in addition that \(s\ge24e-3\).
For towers, unramified inductions are covered by \eqref{calc:110a}, and primitive quadratic cores have \(b\le6e-1\). For ramified quadratic inductions choose a twist-minimal odd core as in the proof of
Proposition~\ref{calcs:D1.50}. A test also induced from the unramified field is already covered. When \(b\le4j-1\), \(3b\le12j-3\le24e-3\), so \eqref{calc:110f} and the low range above suffice. Otherwise \eqref{calc:109i} applies. The resulting statements include every scalar translate. For fields with no quadratic intermediate the stronger bound Proposition~\ref{calcs:D1.54} suffices. The distinct slopes give the conductor identities and trivial pair Euler factors throughout.
\end{proof}

\begin{proposition}[Inversion for sufficiently separated quartic presentations]\label{calcs:D1.60}
The scalar-corrected construction is a bijection between compact isomorphism classes admitting an ordinary totally ramified quartic presentation with odd \(s>6w\), and irreducible Weil classes admitting character induction from such a quartic. It preserves the determinant and all signed scalar factors, and each established quadratic comparison holds in both directions in its stated range.
\end{proposition}
\begin{proof}
For a defining quartic \(D/F\), write \(w=v_D(\mathfrak D_{D/F})-3\) and \(m=(s+1)/2\). We use the corrected construction of \eqref{calc:107a}.

\proofstep{1}{Intrinsic recovery of the inducing lines}\hypertarget{proofstep:3714687}{} 

Let \(Y=\Ind_{W_D}^{W_F}\theta\) be in the Weil family,
let \(L/F\) be the normal closure of \(D/F\), and put
\(r=e(L/D),\qquad W=v_L(\mathfrak D_{L/F})-(4r-1).\)
The conductor formula gives \(\Sw_D\theta=s-w\).
Since \(2m>s-w\), the restriction to \(U_D^m\) has an ordinary
coefficient \(\beta\) for the raw character of conductor
\(\pp_D^{1-w}\). Its valuation is \(-s\), by the last
nontrivial grade \(s-w\ge m\). In particular it generates \(D\).

Let \(b\) be the last upper break of \(L/F\). The permutation
action on the four conjugates is faithful. Every nontrivial
ramification subgroup is normal and hence has at most two orbits,
so integration of the fixed-space codimension gives \(2b\le w\).
For the regular representation of \(\Gal(L/F)\),
the Swan conductor is \(f(L/F)W\) by the induction formula.
The ramification subgroups have order at most \(4r\), so their
codimension in that representation is at most \(f(L/F)(4r-1)\).
Thus
\begin{equation}\label{calc:111a}
\fitmath{.86\linewidth}{W\le(4r-1)b\le(4r-1)w/2,\qquad
 \psi_{L/F}(u)=4ru-W\quad(u>b).}
\end{equation}
The inverse Herbrand formula follows by integrating
\([G^0:G^v]\), since the same regular-representation integral
gives \(\int_0^b(4r-[G^0:G^v])\,dv=W\).

Normalize a uniformizer \(a=\varpi_F^k\beta^\epsilon\) by choosing
\(\epsilon=\pm1\) and \(k\in\mathbf Z\) with \(4k-\epsilon s=1\).
For its conjugates define \(b_{ij}=4v_F(a_i-a_j)-1\) for \(i\ne j\),
using the extended ground valuation. These numbers are nonnegative,
and for each \(i\) their sum over \(j\ne i\) is \(w\), by the
different of the Eisenstein power basis. Scaling or inverting gives
\(v_L(\beta_i-\beta_j)=r(-s+b_{ij})\).

On \(U_L^{rm}\) the four inducing characters restricted to \(W_L\)
have the respective raw ordinary coefficients \(\beta_i\).
Indeed the norm to each quartic has trace in grade \(m\), and all
terms beyond the trace have grade at least \(2m\) there. The raw
character of \(L\) has conductor \(\pp_L^{1-W}\).
For the quotient of two lines the last nontrivial grade is therefore
\begin{equation*}
\fitmath{.987\linewidth}{a_{ij}=r(s-b_{ij})-W,\qquad
 a_{ij}-rm\ge r(3w-w)-(4r-1)w/2=w/2 .}
\end{equation*}
Here \(s-m=(s-1)/2\ge3w\). This verifies that the claimed last
grade lies in the ordinary range even when \(L/D\) is wild.
By \eqref{calc:111a} and the upper subgroup theorem, the two lines are
distinct on \(W_F^{(s-b_{ij})/4}=W_L^{a_{ij}}\). Their indices satisfy
\(b<s/6<(s-b_{ij})/4 .\)
Consequently \(W_F^{s/6}\) stabilizes each line and the four restrictions
to this single subgroup are pairwise distinct. Its simultaneous
eigenspaces are exactly the four inducing lines. This subgroup
depends only on \(s\), so a second presentation in the stated
family has the very same unordered system of lines. The stabilizer
and its character on one of them recover \(W_D,\theta\) up to
\(W_F\)-conjugacy. This argument allows more than one upper break.

\proofstep{2}{The compact label and its ordinary coefficient}\hypertarget{proofstep:3717724}{} 

For a fixed embedding of \(D\) and fixed \(\beta\), two ordinary
compact types with the same central character and all scalar factors
have identical labels. Indeed their quotient on \(D^\times\)
kills \(F^\times U_D^m\). The compact scalar endpoint formulas give
its value one at \(\beta\) and every \(\beta+t\) of positive scalar
height, because all remaining factors agree. The nonpositive heights
already agree modulo \(U_D^m\) after division by \(\beta\).
These classes generate by \eqref{calc:107q} and the two odd lines, so the
quotient is trivial. The ordinary matrix characters agree as well.

Fix now \((D,\theta)\), and let \(\beta,\beta'\) be two ordinary
coefficients on \(U_D^m\). Raw duality gives
\(v_D(\beta'-\beta)\ge1-w-m\), hence relative grade at least \(m-w\).
For their associated uniformizers \(a,a'\) we have
\(v_D(a'-a)\ge m+1-w>1+\max_{i\ne j}b_{ij}\).
The three other conjugate distances from \(a'\) are therefore the
distances from \(a\). Their sum is \(3+w\). Thus the Eisenstein
polynomial \(p_a\) satisfies \(v_D(p_a(a'))\ge m+4\).

Let \(g\) send the power basis of \(a\) to that of \(a'\).
Both are valuation bases, so \(g\) preserves the full ideal chain.
Denote multiplication by \(x\) by \(M_x\), and the chain-raising
ideals by \(\frP^i\). In the second basis
\(gM_ag^{-1}-M_{a'}\) is zero on the first three vectors and equals
\(-p_a(a')\) on the last. It therefore has chain grade at least
\(m+1\). Scaling or inverting gives
\begin{equation}\label{calc:111b}
\fitmath{.86\linewidth}{gM_\beta g^{-1}-M_{\beta'}\in\frP^{1-m}.}
\end{equation}
Indeed the relative error has grade \(m\) and \(m-s=1-m\).
The ideal on the right is the ordinary trace annihilator of
\(\frP^m\). Further, \(g\) normalizes
\(D^\times(1+\frP^m)\). For any nonzero
\(x=\sum_{i=0}^3 c_i a^i\), replacing \(gM_ag^{-1}\) by \(M_{a'}\)
termwise gives relative grade at least \(m\) in the comparison
with multiplication by \(\sum c_i(a')^i\), since the nonzero
summands have distinct grades modulo four. The reverse inclusion
follows on interchanging \(a,a'\).

Conjugate the inverse compact type from \eqref{calc:107a} at \(\beta\) by
\(g\). By \eqref{calc:111b} it is an ordinary type at \(\beta'\), with the
same central character and scalar factors as the inverse type
obtained directly from \(\theta\) at \(\beta'\). Fixed-coefficient
separation identifies their labels. Thus the compact inverse
is independent of the chosen coefficient. Identifications of a
regular \(D\)-module differ by a linear conjugacy, and transporting
the field and coefficient by an \(F\)-isomorphism preserves the
trace, norm and scalar prescriptions. This also handles conjugacy
of the inducing pair recovered above.

\proofstep{3}{Independence of the compact presentation}\hypertarget{proofstep:3720520}{} 

Suppose two allowed compact presentations give isomorphic
representations. By compact-induction intertwining, conjugate
them so that the extended characters agree on the intersection
of their groups. On the two ordinary matrix subgroups this puts
the difference of the coefficients in
\(\frP^{1-m}+(\frP')^{1-m}\), by duality of the
intersection of lattices. There is a common matrix differing from
each coefficient by the corresponding annihilator. Its relative
error has grade at least \(m\), so it translates either chain by
\(-s\). Scaling it or its inverse as for \(a\) gives a matrix
translating each chain by one. It is topologically nilpotent with
determinant of valuation one, so its characteristic polynomial is
Eisenstein. The ring it generates over \(\OO_F\) is the
valuation ring in the resulting quartic field. Each lattice in
either chain is a fractional ideal on this regular module. The
chains therefore agree up to indexing.

The two uniformizer matrices \(a,a'\) now differ by chain grade
at least \(m+1\). Telescoping noncommuting powers gives
\(p_a(a')\in\frP^{m+4}\), since the fourth power adds
three grades and the lower nonconstant coefficients each add at
least four. View \(a'\) as an element of its field \(D'\) and
choose a nearest root \(a_i\) of \(p_a\) in an algebraic closure.
Put \(\partial(x)=4v_F(x)\). For \(j\ne i\),
\(\partial(a'-a_j)\le\partial(a_i-a_j)\) by nearestness and
the ultrametric inequality. Consequently
\begin{equation}\label{calc:111c}
\fitmath{.86\linewidth}{m+4\le\partial(p_a(a'))\le
          \partial(a'-a_i)+3+w,\qquad
 \partial(a'-a_i)\ge m+1-w>1+\max_{j\ne i}b_{ij}.}
\end{equation}
If \(p_a(a')=0\), choose \(a_i=a'\) directly. Krasner's lemma
otherwise gives \(F(a_i)\subset F(a')\), hence equality by degree.
In particular the two fields are isomorphic and their wild
differents agree. This argument needs the separation bound only
for the first presentation.

Transport the second field to the first using \(a_i\mapsto a\).
Its coefficient \(\beta''\) differs from \(\beta\) by relative
grade at least \(m-w\), by \eqref{calc:111c}. The first corrected character
is therefore ordinary also at \(\beta''\) by the raw trace ideal.
At \(\beta''\) its inverse compact label from \eqref{calc:107a} has the same
central character and all the same scalar factors as the
transported second label, since the original compact inductions
were isomorphic. Fixed-coefficient separation identifies the two
labels, and the fixed-coefficient bijection identifies their
corrected inducing characters. Thus the Weil output is independent
of the compact presentation.

\proofstep{4}{Inverse maps and scalar twists}\hypertarget{proofstep:3723235}{} 

Every Weil presentation in the stated family supplies the ordinary
coefficient used above. Its inverse from \eqref{calc:107a} returns the same
inducing character on correcting again. In the other direction,
the inverse may use the original inducing pair and coefficient,
and recovers the original compact label. The preceding arguments
make both composites identities on isomorphism classes.

For clarity, scalar twisting also gives a well-defined extension
to the corresponding twist orbits. Two minima of odd Swan \(s\)
in one such orbit differ by a scalar of height \(h<s/4\), since
the other possibility has Swan \(4h>s\). Its ground ordinary
coefficient \(t\) may be taken zero for tame or unramified twists.
The twisted compact and inducing labels are obtained by multiplying
the field labels by \(\chi\circ N_D\), with common coefficient
\(\beta+t\) of the original valuation. This is ordinary on the
required subgroups by the determinant and norm expansions, since
\(2m>4h\). The old correction still has the required restriction
and kernel, and all scalar identities for these twists hold by
applying the originals to products of characters. Uniqueness in
\eqref{calc:107a} therefore gives the same correction at the shifted
presentation. The minimal maps commute with such twists, which
proves consistency on the whole orbit.

The argument for the inverse used the signed scalar comparisons
and ordinary compact intertwining. It requires no assertion that
scalar factors distinguish arbitrary quartic representations.
For a range where rank-two comparisons have also been proved, an
inverse pair has these same signed identities because its forward
image is the given parameter. On twisting the source the rank-two
test is replaced by its corresponding scalar translate, so the
full comparison passes to the orbits when the proved test range
includes those translates.

\proofstep{5}{Two-sided comparison for odd \(s>48e\)}\hypertarget{proofstep:3725160}{} 

For odd minimum Swan conductor \(s>48e\), every compact type
has a totally ramified quartic defining field. On the Weil side
the same holds by the induction theorem for \(s>16e\). The derivative
bound gives \(w\le8e\), so both \(s>6w\) and \(s\ge24e-3\)
hold for every presentation. Proposition~\ref{calcs:D1.59}
therefore supplies all signed tests for the bijection and its
scalar twists, independently of the defining field.
\end{proof}

\begin{proposition}[Scalar correction and inversion at the different bound]\label{calcs:D1.61}
For any totally ramified quartic defining field, the scalar comparison, fixed-coefficient bijection, and inverse on isomorphism classes hold for ordinary odd presentations with \(s\ge4w-1\). The correction is computed from the arithmetic field label, is trivial on \(U_D^{2w}\), and restricts to the permutation determinant on \(F^\times\).
\end{proposition}
\begin{proof}
Put \(w=v_D(\mathfrak D_{D/F})-3\). For the ordinary odd
quartic presentations and inducing lines under consideration, write
\begin{equation}\label{calc:112a}
\fitmath{.86\linewidth}{s\ge4w-1,\qquad m=(s+1)/2,\quad l=m-w.}
\end{equation}
We compute the correction from the arithmetic label without
assuming that it is trivial on the residual Tate lattice.

\proofstep{1}{Arithmetic input and the scalar endpoint laws}\hypertarget{proofstep:3727182}{} 

Take an arithmetic field character \(\theta\) ordinary at \(\beta\)
on \(U_D^m\), with \(v_D\beta=-s\). Then \(m\ge2w,\ l\ge w\ge1\),
\(2l\ge m,\qquad 3l\ge s+1-w,\qquad s-w\ge m .\)
The last inequality follows from \(m\ge w+1\). Thus \(\theta\)
has Swan \(s-w\). Formula \eqref{calc:107b} with label \(\theta\) gives its
refinement \(Q_\theta\) on \(\pp_D^l\). Define the
prescribed values by \eqref{calc:107c} with this refinement. The full
stationary calculation now uses the arithmetic character itself
on every residual support.

Here are the precise changes to that calculation. For the lower
branch take \(L=l\), and for the upper branch take
\(L=2h+1-w\), where \(h=-v_Ft\) is the scalar height. For
\(x\in\pp_D^L\) write \(e_i(x)=e_{i,D/F}(x)\).
The trace ideal and the common leading residue of the four
conjugates imply
\begin{equation}\label{calc:112b}
\fitmath{.86\linewidth}{\begin{aligned}
  v_D\Tr x&\ge L+w,\qquad
  v_D e_2(x)\ge2L+1,\\
  v_D e_3(x)&\ge3L+w,\qquad v_D e_4(x)\ge4L .
 \end{aligned}}
\end{equation}
The strict second bound uses \(\binom42=0\) in the residue field
and transitivity of wild inertia. For the cubic bound use
\(3e_3=e_2\Tr x-\Tr x \,\Tr(x^2)+\Tr(x^3)\).
In the lower branch,
\(3l+w=3m-2w\ge2m\) and \(4l\ge2m\), both greater than \(s\).
In the upper branch \(h\ge w\), so
\(3L+w=6h+3-2w>4h\) and \(4L>4h\).
In either case \(L+w>2h,\ 2L+1>2h\), and all terms of degree
at least three are killed by the scalar ordinary law. This proves
the same scalar phase \(\psi_F(-t e_2(x))\) on the whole residual
lattice. The ordinary input grades \(m\) and \(2h\), the upper
reference and the formal nonpositive heights are as in \eqref{calc:107c}.
In particular \eqref{eq:calculation-73} holds with \(Q_\theta\) for every change of
the arithmetic label.

The exact-relation proof \eqref{calc:107e}--\eqref{calc:107o}
applies to the arithmetic offsets. For every defining field,
\eqref{calc:112b} and the valuation-basis construction before
\eqref{calc:107g} give a bilinear lift of the second minor
with loss at most \((w-1)/4\) in both orientations. This is
strictly smaller than the gain \(w/4\) in the trace squares.
In particular the
critical polynomial in the two uniformizer coordinates still has
both odd coefficients in \(2\pp_F\). Thus the prescriptions
define a character \(M_\beta(\theta)\) on all of \(D^\times\)
by \eqref{calc:107p}--\eqref{calc:107q}. The initial finite cutoff in \eqref{calc:107p} can be
larger than \(m\).

We sharpen \eqref{calc:107r} at the boundary. At an odd line grade
\(g\ge2w-1\), a lower scalar changes the unit phase by an
exponent of grade at least
\(-s+g+2l+1=g+2-2w>0 ,\)
using \eqref{calc:112b}. At such an upper grade \(4h-s=g\), the support
starts at \(2h+1-w\ge m\), so the normalized upper unit value
is one as well. For grade \(n\equiv2\bmod4,\ n\ge2w\), use
\eqref{calc:107q} with \(k=1\) and second increment of grade \(n-1\).
The value on that increment is one. If $n=2$, then $w=1$,
and the sum of the two increments is zero or lies on the same line
at an odd grade $\ge 1=2w-1$. Thus all three units have value one.
For $n>2$ the first increment keeps its grade on adding the second.
In the comparison of the first and third units the estimates
following \eqref{calc:107q} each gain
one grade by \eqref{calc:112b}, giving \(n-2w+1>0\).
At ground grades \(n\equiv0\bmod4,\ n\ge2w\), the determinant
character is trivial, since the last permutation break \(b\)
satisfies \(2b<w\). Indeed the codimension is at least two
through the nontrivial upper interval, and is three on a positive
initial interval where wild inertia is transitive.
Successive residue cancellation up to \eqref{calc:107p} now proves
\begin{equation}\label{calc:112c}
\fitmath{.86\linewidth}{M_\beta(\theta)|_{U_D^{2w}}=1 .}
\end{equation}
Consequently \(\Lambda=\theta/M_\beta(\theta)\) is ordinary at
\(\beta\) on \(U_D^m\). The arithmetic factors in \eqref{calc:107c}
are precisely those of \(\theta\), and the compact endpoints are
those of \(\Lambda\). Division therefore gives every signed scalar
identity, including the standard root, with this single pair.
The determinant uses the prescribed ground restriction.

\proofstep{2}{Conductor decrease for correction quotients}\hypertarget{proofstep:3731341}{} 

Suppose that \(\theta,\theta'\) are ordinary at the same
\(\beta\), and put \(\zeta=M_\beta(\theta')/M_\beta(\theta)\).
If \(\theta'/\theta\) kills \(U_D^l\), then \(\zeta=1\) by
\eqref{calc:107b}--\eqref{calc:107c}. Now fix \(l\le N\le2w-1\)
and assume that \(\theta'/\theta\) is trivial on \(U_D^{N+1}\).
We shall prove
\begin{equation}\label{calc:112d}
\fitmath{.86\linewidth}{\zeta|_{U_D^N}=1.}
\end{equation}
The quotient of labels on \(U_D^l/U_D^m\) is additive in the
increment, since \(2l\ge m\). Realize the change of refinement
as \(Q_{\theta'}(x)=Q_\theta(x)\psi_D(\beta a x)\) with
\(v_D a\ge A=s-w-N\ge l\)
by the annihilator of \(\pp_D^{N+1}\).
We may assume \(N<m\), as follows already from the bounds.
Write \(T_t=\beta/(\beta+t)\), \(Y_t=T_t a\). Formula \eqref{eq:calculation-73} gives
\begin{equation*}
\fitmath{.987\linewidth}{\zeta(\beta+t)=Q_\theta(Y_t)^{-1}
                                   \psi_F(t e_2(Y_t)).}
\end{equation*}
The ground restriction of \(\zeta\) is one.

First consider an odd grade \(g\ge N\). On the lower line,
\(v_D(t)=-s+g,\ v_D(T_t-1)=g\), so \(Q_\theta(Y_t)=Q_\theta(a)\).
On the upper line,
\(v_D(t)=-s-g,\ v_D(T_t)=g\), so \(Q_\theta(Y_t)=1\).
Indeed \(A+g\ge s-w\ge m\), and \(Q_\theta\) is invariant under
addition by \(\pp_D^m\) on \(\pp_D^l\).
In either case
\begin{equation*}
\fitmath{.987\linewidth}{v_D(t e_2(Y_t))\ge-s+2A+g+1
                         \ge s-2w-N+1\ge1 .}
\end{equation*}
Dividing respectively by \(\zeta(\beta)\) or \(\zeta(t)\) proves
the trivial unit value.

For \(n\equiv2\bmod4,\ n\ge N\), put \(k=n-1\). Either \(k\ge N\),
or \(n=N\) and \(N\le2w-2\). In both cases
\begin{equation}\label{calc:112e}
\fitmath{.86\linewidth}{A+k\ge m,\qquad -s+2A+k+1\ge1 .}
\end{equation}
In the exceptional second case the first inequality uses
\(s-w-1\ge m\) for \(w\ge2\), and that case cannot occur for
\(w=1\). The preceding odd-line argument therefore also gives
the value one at grade \(k\).

In \eqref{calc:107q} choose \(y,z_1\) of grades \(1,k\) on the same line.
It remains to show that \(\zeta(1+y+z_1)=\zeta(1+y)\).
For the lower line let \(t=\beta y,\ t'=\beta(y+z_1)\).
Then \(v_D(t'-t)=-s+k,\ v_D(Y_{t'}-Y_t)\ge A+k\).
For the upper line let \(t=\beta/y,\ t'=\beta/(y+z_1)\).
When \(k>1\) one has
\(v_D(t'-t)=-s+k-2,\ v_D(Y_{t'}-Y_t)\ge A+k\), since
\(T_t=y/(1+y)\). The case \(k=1\) needs no division by
\(y+z_1\): \eqref{calc:112e} makes the odd-line argument valid for every
grade at least one, including both units and their sum, with
the zero increment giving one.

For \(k>1\) the \(Q_\theta\) factors are identical by \eqref{calc:112e}.
To compare the two remaining exponents use
\begin{equation*}
\fitmath{.987\linewidth}{e_2(X+Z)-e_2(X)
       =e_2(Z)+\Tr(X)\Tr(Z)
                       -\Tr(XZ).}
\end{equation*}
The polar terms have grade at least \(v_D X+v_D Z+w\).
On the lower line both \(Y\)'s have grade at least \(A\), and on
the upper line at least \(A+1\). Thus the term with \(t'-t\)
has grade at least \(-s+2A+k+1\) on both lines. The polar terms
multiplied by \(t\) have grade at least \(-s+2A+k+w\), and the
remaining pure square satisfies at least the same required bound
\(-s+2A+k+1\) by \eqref{calc:112b}. All these grades are positive by \eqref{calc:112e}.
This proves the equality and triviality on the generators \eqref{calc:107q}.
The ground grades contribute one automatically. Descending from
\eqref{calc:112c} by successive residues proves \eqref{calc:112d}.

\proofstep{3}{Solving for the arithmetic label}\hypertarget{proofstep:3734974}{} 

Fix a compact label \(\Lambda\). Starting with \(\theta_0=\Lambda\),
iterate on the field characters
\begin{equation}\label{calc:112f}
\fitmath{.86\linewidth}{\theta_{i+1}=\Lambda\,M_\beta(\theta_i).}
\end{equation}
Every iterate is ordinary at \(\beta\) on \(U_D^m\) by \eqref{calc:112c}.
The first successive quotient kills \(U_D^{2w}\).
By \eqref{calc:112d} the successive quotients then kill successively
\(U_D^{2w-1}, U_D^{2w-2},\ldots,U_D^l\), omitting the steps if
\(l\ge2w\). The next quotient is identically one. Thus \eqref{calc:112f}
stabilizes after finitely many steps, giving exactly
\(\theta/M_\beta(\theta)=\Lambda\). For two fixed points the
same quotient argument starts at \(U_D^{2w}\) and ends at one,
so the fixed point is unique. This proves the two-sided
fixed-coefficient statement. In particular no continuity or
choice of a limiting character is needed.

\proofstep{4}{Recovery of the inducing line and compact presentation}\hypertarget{proofstep:3735901}{} 

To extend the inverse on classes, retain \(L/F,r,W,b_{ij}\)
from \eqref{calc:111a}. Write \(W=rw+w_0\) by transitivity, with
\(w_0=v_L(\mathfrak D_{L/D})-(r-1)\). We have
\begin{equation}\label{calc:112g}
\fitmath{.86\linewidth}{w_0/r\le w/2 .}
\end{equation}
For a primitive field the normal closure over \(D\) is tame.
For a quartic with a quadratic intermediate \(R\), the only
remaining case is a ramified quadratic \(L/D\) with group of
the normal closure dihedral of order eight. Here \(r=2\).
The subgroup over \(R\) is the Klein group generated by the
two block transpositions. They are conjugate in the full group.
One fixes \(D\), so both have the same lower break \(w_0\) by
compatibility of the lower groups with subgroups. Their product
also belongs to the lower group at \(w_0\). Thus \(L/R\) is
totally ramified with full group through upper index \(w_0\).
By compatibility with quotients the break of \(D/R\) is at least
\(w_0\). Since \(w=2w_{R/F}+w_{D/R}\), this proves \eqref{calc:112g}.

For a tower the normal closure has degree at most eight, so
\(r\le2\). Each \(b_{ij}\) is positive by transitivity of
wild inertia on the four uniformizers and its trivial action
on the initial grade. Since \(r b_{ij}\) is integral, the two
other increments in the sum \(w\) contribute at least one.
Hence \(b_{ij}\le w-1\). In the primitive case the point
stabilizer is transitive on the three other embeddings, so
\(b_{ij}=w/3\), giving the same bound unless \(w=1\).
At the integer
\(a_{ij}=r(s-b_{ij})-W\)
the trace to each inducing quartic has grade at least
\(\lceil(a_{ij}+w_0)/r\rceil=\lceil s-w-b_{ij}\rceil\ge m\).
Here \(s-m\ge2w-1\), and when \(w=1\) the inequality holds by
the ceiling. The nonlinear norm terms have quartic grade at least
\(2a_{ij}/r\ge 2s-5w+2>s-w\)
when \(b_{ij}\le w-1\). For \(w=1\) use \(w_0=0\) and
\(2(s-1-1/3)>s-1\) for \(s\ge3\). Thus the inducing characters
on \(U_L^{a_{ij}}\) still have their ordinary raw coefficients.
Their quotient is nontrivial there by the different, exactly as
in \eqref{calc:111a}. This computation uses the trace ideal at \(a_{ij}\),
so the stronger bound \(a_{ij}\ge rm\) is unnecessary.

The inequalities \(b<s/6<(s-b_{ij})/4\) follow from \(2b<w\),
\(s\ge4w-1\) and the bounds just given. The inducing character has Swan \(s-w\), so its induction
has Swan \(s\). Since \(s/4>b\), the four conjugates above the
permutation break have common last break \(s/4\), as in
\eqref{calc:107a}. In particular their induction is irreducible
by integrality of Swan on each constituent. The subgroup
\(W_F^{s/6}\) recovers all four lines. In \eqref{calc:111b}--\eqref{calc:111c} the needed strict
inequality is \(m-w>\max b_{ij}\), true since \(m-w\ge w\)
and \(b_{ij}<w\). Compact fixed-coefficient separation is unchanged.
We use the fixed-point inverse \eqref{calc:112f} at every occurrence of the old
fixed-label bijection. This gives the same inverse on classes and
the same consistency under scalar twisting. The fixed-coefficient
uniqueness used there follows because every pair with the endpoint identities must have correction \(M_\beta(\theta)\),
by \eqref{calc:107c}, its ground restriction and generation. This completes
the scalar and inverse assertions at \eqref{calc:112a}.

\proofstep{5}{Signed tests without an endpoint gap}\hypertarget{proofstep:3738682}{} 

The unramified argument of \eqref{calc:110a}--\eqref{calc:110e} now starts from \(\theta\) and \(\widetilde\theta=\theta\circ N_{E/D}\), with both corrections computed on the arithmetic side. Formula \eqref{calc:110b} holds for these labels since \(2l\ge m,\ 3l\ge s+1-w\); the proof of \eqref{calc:110a} is unchanged. Dividing out the corrections gives precisely the prescribed compact unramified lift. The formal transfer in \eqref{calc:110d} uses the same
valuation-basis lift with loss \((w-1)/4\) also when the
defining field has no quadratic intermediate. Thus the unramified tests work throughout \eqref{calc:112a}.

For odd \(s>4w\) all the ramified quadratic tests of \eqref{calc:108a} also work. In the tower case \eqref{calc:108c} only needs \(t>w\), \(t>2j\): then \(t>4A\) and \(6\ell\le3w/4<t\). For a primitive defining field the break of the quadratic restriction is \(\max(j,4j-w)\) by \eqref{calc:18}, also bounded by \(\max(2j,4j-w)\). The proof of \eqref{calc:108d}--\eqref{calc:108e} therefore works unchanged, using the arithmetic offset from \eqref{calc:112b}. After this actual localization apply the formal identity
following \eqref{calc:109i} to the arithmetic offsets. In
particular for a primitive field this invokes the independent
high-conductor comparison at the scaled coefficients. In moving a lower scalar to the source, the two ordinary labels at the shifted coefficient still have their old correction by the signed scalar identities and uniqueness. These conclusions do not assume that the compact and arithmetic refinements agree below the ordinary group.

In particular the comparison is uniform for odd \(s>32e\).
Indeed \(w\le8e\), and the only remaining cores have \(3b\le24e-3<s\), including the primitive ones. For these \(b\le8e-1<s/4\), so the strict lower comparison after a lower twist, and the two-scalar factorization after an upper twist, suffice directly. Equations \eqref{calc:111a}--\eqref{calc:112a} give the inverse and the high-Swan induction theorem covers the Weil side. All scalar-twist orbits are included.
\end{proof}

\section{Precision of ordinary coefficients and the residual phase}\label{sec:end-D1}\runningguide{Part \thepart\quad\S\thesection\qquad Precision of ordinary coefficients and the residual phase}

We determine the precision to which an ordinary coefficient can be
changed without altering the comparison. The remaining phase must
define a character, so its multiplicativity is part of the argument.

\subsection{Adapted coefficients and joint comparison}

\begin{lemma}[Adapted ordinary coefficients above the larger different]\label{calcs:D1.62}
Suppose \(s>24e\) is odd and \(6e<w\le8e\). Put \(\alpha=\lfloor(w-4e)/2\rfloor\) and \(m=(s+1)/2\). Every compact class admits a presentation whose field label is ordinary on \(U_D^{m-\alpha}\), with the original ordinary matrix group. Two adapted presentations of the same class identify their fields and agree relatively to grade at least \(m+\alpha-w\).
\end{lemma}
\begin{proof}
Here is the compact change-of-coefficient argument needed for the largest differents. Assume \(s>24e\) odd, \(6e<w\le8e\), and write
\begin{equation}\label{calc:113a}
\fitmath{.86\linewidth}{g=w-4e,\quad \alpha=\lfloor g/2\rfloor,\quad
 m=(s+1)/2,\quad m_0=m-\alpha,\quad
 A_0=m-w\ge4e+1 .}
\end{equation}
The compact argument here works for \(0\le\alpha\le2e\). Call a compact presentation adapted if its field label is ordinary at the defining coefficient already on \(U_D^{m_0}\). The ordinary matrix group stays \(1+\frP^m\), with \(\frP\) the radical of the full chain order. Every such compact class has an adapted presentation. When two adapted presentations induce isomorphic representations, the fields can be identified so that the two coefficients differ relatively by grade at least \(m+\alpha-w\), the precision for the earlier field group.

\proofstep{1}{Companion-polynomial adaptation and field recovery}\hypertarget{proofstep:3742248}{} 

We apply Lemma~\ref{calcs:D1.66}, whose
proof uses only the ordinary matrix character, the last-coordinate
pairing and the common-chain argument \eqref{calc:111c}.
Its hypotheses hold since \(s>24e>16e\) and
\(\alpha\le2e\le\lfloor w/2\rfloor\). It produces an adapted
presentation with the same wild different; the new uniformizer
polynomial differs from the original one in weight at least \(m+4\).

This polynomial change already identifies the resulting field with
\(D\). Indeed every conjugate increment \(b_{ij}\) is at most \(4e\).
For a quadratic tower the sibling increment is the relative quadratic
break, at most \(4e\), and the other two increments have sum twice
the ground quadratic break, at most \(4e\). For a primitive quartic
they are \(w/3<2e\). Thus
\(m-w\ge4e+1>\max b_{ij}\), and the nearest-root argument of
\eqref{calc:111c} gives the required field identification.
The extended compact character is unchanged by the companion
construction, so this is an adapted presentation of the original class.

For two adapted presentations of that class, the perfect pairing
\eqref{calc:116d}--\eqref{calc:116e} improves their polynomial agreement to
weight \(m+\alpha+4\). The same nearest-root argument gives
\begin{equation}\label{calc:113e}
\fitmath{.86\linewidth}{v_D\bigl((\beta'-\beta)/\beta\bigr)\ge m+\alpha-w .}
\end{equation}
Conversely this relative precision in one field preserves the other
conjugate distances, hence gives polynomial agreement of weight
\(m+\alpha+4\). By the same pairing the transported field label
remains ordinary at its coefficient on \(U_D^{m_0}\). This proves
both the adaptation and its compatibility with changing presentation.
\end{proof}

\begin{proposition}[Adapted scalar comparison above twenty-four times the ramification index]\label{calcs:D1.63}
For \(6e<w\le8e\) and odd \(s>24e\), the adapted ordinary construction gives the determinant and all signed scalar local factors, with compatible field-label inversion. Its correction satisfies the unramified norm law, so all unramified quadratic induction tests also agree.
\end{proposition}
\begin{proof}
Let \(6e<w\le8e,\ s>24e\) odd, \(g=w-4e,\ \alpha=\lfloor g/2\rfloor\). We use
\begin{equation}\label{calc:114a}
\fitmath{.86\linewidth}{m=(s+1)/2,\quad m_0=m-\alpha,\quad W_0=w-2\alpha,\quad
 l_0=m_0-W_0=m+\alpha-w,\quad s_0=s-2\alpha .}
\end{equation}
Here \(W_0=4e+(g\bmod2),\ s_0-4W_0\ge4e-1\ge3\).
Fix \(v_D\beta=-s\). At this coefficient call a field label adapted if
it is ordinary at \(\beta\) on \(U_D^{m_0}\). The scalar endpoint laws
give a bijection between adapted arithmetic and compact field labels,
with correction trivial on \(U_D^{8e+3}\). This assertion concerns
field labels at a common adapted coefficient. The compact choice was proved in \eqref{calc:113a}.

Start with the arithmetic label \(\theta\). Its actual refinement
\(Q_\theta\) is \eqref{calc:107b} on \(\pp_D^{l_0}\), since
\(2l_0\ge m_0,\ 3l_0\ge s+1-w\). It is trivial on grade \(m_0\),
whose polar annihilator is precisely grade \(l_0\).
For \(v_D x\ge L\) the bounds used below are
\begin{equation}\label{calc:114b}
\fitmath{.86\linewidth}{v_D\Tr x\ge L+w,\quad
 v_D e_2(x)\ge 2L+g,\quad
 v_D e_3(x)\ge3L+w,\quad v_D e_4(x)\ge4L .}
\end{equation}
We use the trace ideal and \(2e_2=(\Tr x)^2-\Tr(x^2)\).
The cubic estimate follows from the third Newton identity, with
\(3\) a unit.

\proofstep{1}{Actual stationary sums and exact relations}\hypertarget{proofstep:3745761}{} 

We use \eqref{calc:107c} with \(Q_\theta\). For the two scalar branches the
ordinary and residual grades on \(D\) are respectively
\begin{equation}\label{calc:114c}
\fitmath{.86\linewidth}{(J,L)=(m_0,l_0)\quad (4h<s),\qquad
 (J,L)=(2h+1-\alpha,\ 2h+\alpha-w)\quad (4h>s).}
\end{equation}
In the upper branch \(2h\ge m\), so \(J\ge m_0\) and \(L\ge l_0\).
The extra one in the upper ordinary grade avoids a possible equality
\(v_D(t e_2)=0\) when \(g=2\alpha\).
On both ordinary groups \(J+w>2h,\ 2J+g>4h\). On both residual
groups
\(L+w>2h,\qquad 2L+g>2h,\qquad 3L+w>4h,\qquad 4L>4h .\)
Indeed \(m>2W_0,\ m+3\alpha>2w,\ m>2(w-\alpha)\), and the upper
branch has \(h>w-\alpha\) since \(w-\alpha\le6e\).
Thus the ground norm phase is exactly \(\psi_F(-t e_2(x))\) throughout
the residual group. The argument of \eqref{calc:107c} applies to the normalized
Tate sums, including the upper reference without \(\theta\).
Nonpositive heights give the zero-endpoint phase as in \eqref{calc:107c}.
In particular every scalar offset is immaterial.

For the formal exact-relation argument one can still vary the source
offset on the entire original midpoint of grade \(m\). Indeed the
Gaussian quotients for a change \(u_D\mapsto u_D-\beta a\) are
identically \eqref{eq:calculation-73} for \(v_D a\ge m-w\), by square completion. The trace
of \(T_t a\), \(T_t=\beta/(\beta+t)\), has \(D\)-grade at least
\(m+\max(0,4h-s)>2h\). This removes the scalar offset from every
such quotient. The polynomial proof \eqref{eq:calculation-74}--\eqref{calc:10}, \eqref{calc:107e}--\eqref{calc:107o} therefore
applies to the formal Gaussian list, and hence to its adapted subset.
It requires no assertion that the other offsets are adapted. This
proves multiplicativity on all exact relations.

\proofstep{2}{Uniform kernel of the endpoint character}\hypertarget{proofstep:3747583}{} 

Write \(M_\beta(\theta)\) for the endpoint character so obtained.
At odd unit grade \(k>2W_0\) a lower endpoint has scalar exponent
of grade at least
\(-s+k+2l_0+g=k+1-2W_0+(g-2\alpha)>0 .\)
At this grade an upper endpoint has \(L\ge m_0\), so its normalized
value is one as well. Thus \eqref{calc:107p} gives the same initial finite
cutoff. Ground grades \(n\ge8e+3\) are killed by \(\Delta_D\), since
\(n/4>2e\) and it is quadratic.

For \(n\equiv2\pmod4,\ n\ge8e+3\), use \eqref{calc:107q} with first grade one,
second grade \(n-1\). At the lower line the change of scalar phase has
grade at least \(n-2W_0+g-2\alpha>0\).
At the upper line put \(t=\beta/y,\ t'=\beta/(y+z_1)\), so
\(v_D(t'-t)=-4h+n-2\). On the common upper residual group of
grade \(L=2h+\alpha-w\) the change has grade at least
\begin{equation*}
\fitmath{.86\linewidth}{n-2W_0-2+(g-2\alpha)>0}
\end{equation*}
because \(n\ge8e+6\). This estimate applies to both upper sums,
after dividing out the ground determinant. It gives
the missing comparison in \eqref{calc:107q}, and successive residue cancellation
now gives
\begin{equation}\label{calc:114e}
\fitmath{.86\linewidth}{M_\beta(\theta)|_{U_D^{8e+3}}=1 .}
\end{equation}
\proofstep{3}{Inverse on adapted field labels}\hypertarget{proofstep:3748807}{} 

Since \(m_0\ge10e+1\ge8e+3\), the label
\(\Lambda=\theta/M_\beta(\theta)\) is adapted and has all the
scalar identities. The inverse uses the conductor contraction
of \eqref{calc:112d}--\eqref{calc:112f}. Here are the adjusted bounds, so that triviality
on the entire residual group is not assumed.

For \(l_0\le N\le8e+2\), let the quotient of two adapted arithmetic
labels kill \(U_D^{N+1}\). The change of refinement is
\(\psi_D(\beta a x)\) with
\(v_Da\ge A=s-w-N=s_0-W_0-N\ge l_0 .\)
For any odd-line grade \(k\ge N-1\) one has
\begin{equation}\label{calc:114f}
\fitmath{.86\linewidth}{A+k\ge s-w-1\ge m_0,\qquad
 -s+2A+k+g\ge s-w-4e-N-1\ge4e-2>0 .}
\end{equation}
In \eqref{eq:calculation-73}, \(Y_t=T_ta\) thus agrees with \(a\) modulo grade \(m_0\)
on the lower line and with zero on the upper line. The exponent
\(t e_2(Y_t)\) vanishes by \eqref{calc:114f}. For a missing even grade
\(n\ge N,\ n\equiv2\pmod4\), use first grade one and
\(k=n-1\) in \eqref{calc:107q}. In the first and third units the difference
of the two \(Y\)'s has grade at least \(A+k\). The term with
\(t'-t\) has grade at least \(-s+2A+k+g\) on either line, since
the upper line gains one grade in each \(Y\). The polar term has
grade at least \(-s+2A+k+w\); the pure difference square has at
least the same required positive lower bound in \eqref{calc:114f}.
Thus the quotient of corrections kills \(U_D^N\), by generation
and \eqref{calc:114e}. A change already trivial on \(U_D^{l_0}\) does not
alter the correction at all.

Starting with \(\theta_0=\Lambda\), the iteration
\(\theta_{i+1}=\Lambda M_\beta(\theta_i)\) remains adapted by
\eqref{calc:114e}, and the successive quotients descend from cutoff
\(8e+3\) to \(l_0\) or below, then become one. The same argument
proves uniqueness. The ground restriction and scalar normalization
are exactly those of \eqref{calc:107c}. This proves the adapted fixed-coefficient
statement.

\proofstep{4}{Inversion on classes at the largest different}\hypertarget{proofstep:3750775}{} 

For \(s>24e\) the adapted construction at \(w>6e\), together with \eqref{calc:112a} at \(w\le6e\), gives the inverse on isomorphism classes. We supply the ramification and compatibility checks.

We use \(L,r,W,w_0,b,b_{ij}\) from \eqref{calc:111a}, \eqref{calc:112g}, with \(b\) the last permutation break. Uniformly for all defining fields
\begin{equation}\label{calc:114g}
\fitmath{.86\linewidth}{b\le4e,\qquad \max b_{ij}\le4e,\qquad w_0/r\le2e .}
\end{equation}
For towers the first two follow from \(2b\le w\) and the conjugate-increment bound in \eqref{calc:113a}. In the only case of wild \(L/D\), the proof of \eqref{calc:112g} gives \(w_0\le w_{D/R}\le4e\) and \(r=2\). For a primitive field the conjugate increments are \(w/3<2e\) and \(L/D\) is tame.

Every arithmetic inducing line has Swan \(s-w\) by induction. It has an ordinary coefficient at the required grade, since \(2m_0>s-w\) and \(s-w\ge m\), with \(\alpha=0\) for \(w\le6e\). The coefficient has valuation \(-s\). In the other direction the constructed induction is irreducible by the break and Swan argument of \eqref{calc:107a}, since \(s/4>b\). At the pairwise grade \(a_{ij}=r(s-b_{ij})-W\) of \eqref{calc:111a} the trace to either inducing field has grade at least
\begin{equation*}
\fitmath{.987\linewidth}{\lceil s-w-b_{ij}\rceil\ge s-12e\ge m,
 \qquad 2a_{ij}/r-(s-w)=s-w-2b_{ij}-2w_0/r\ge s-20e>0 .}
\end{equation*}
Thus higher norm terms are killed and the line quotients are nontrivial there, as in \eqref{calc:112g}. Since \(b<s/6<(s-b_{ij})/4\), the common subgroup \(W_F^{s/6}\) recovers all four lines simultaneously.

On the compact side, \(m-w>4e\) suffices for \eqref{calc:111b}--\eqref{calc:111c} to identify the two fields, even when comparing different presentations before knowing their differents agree. If \(w>6e\), first adapt each presentation by \eqref{calc:113a}. Two adapted isomorphic presentations have coefficients at relative precision \(l_0=m+\alpha-w\) by \eqref{calc:113e}. Conversely, any two adapted coefficients of one arithmetic label have at least this relative precision by raw duality. In the latter case transport the inverse compact label at the first coefficient to the second by the power-basis change; \eqref{calc:116d}--\eqref{calc:116e} preserves the adapted ordinary law. Its scalar factors and central character agree with those of the compact inverse at the second coefficient, so compact separation at that fixed coefficient identifies the labels. In the former case the arithmetic label at the first coefficient is ordinary also at the second on \(U_D^{m_0}\). Its compact inverse there and the second compact label have the same scalar factors and central character. Separation followed by the fixed-coefficient inverse gives equality on the arithmetic side as well. This proves both independence assertions. At \(w\le6e\) use \eqref{calc:112a} directly.

A twist below the odd source depth preserves the adapted presentation with coefficient \(\beta+q\): at grade \(m_0\), \(m_0+w>2h,\ 2m_0+g>4h\), and the higher coefficients vanish by \eqref{calc:114b}. For tame or unramified twists take \(q=0\). The scalar identities for the twisted pair follow by composition, so uniqueness gives equivariance as in \eqref{calc:111a}. Thus the inverse extends to scalar-twist orbits.

For the unramified quadratic test use \eqref{calc:110a} with the arithmetic label and its norm pullback, as after \eqref{calc:112g}. On the unramified extension \(m_0,l_0\) are unchanged, the pullback is ordinary at grade \(m_0\) since \(2m_0>s-w\), and \eqref{calc:110b} holds on grade \(l_0\) by the two refinement inequalities before \eqref{calc:114b}. The formal offset calculation at the original midpoint still applies by \eqref{calc:114c}. Hence all unramified quadratic tests match.
\end{proof}

\begin{proposition}[Joint comparison for the larger-different towers]\label{calcs:D1.64}
For a totally ramified quartic with \(w>6e\) and odd \(s>24e\), the adapted scalar construction has all signed rank-two test factors, including every scalar translate of a ramified quadratic core. The conductor and Euler factors agree, and multiplicativity supplies the reducible and special tests.
Together with the smaller-different cases, this gives a purely
local bijection between rank-four supercuspidals and irreducible
rank-four Weil representations over every finite \(F/\mathbf Q_2\)
at odd minimum Swan conductor \(s>24e\). It preserves determinants
and signed factors against ranks one and two and is compatible
with scalar twists on the entire corresponding orbits.
\end{proposition}
\begin{proof}
Let \(D/F\) be a totally ramified quartic of wild different \(w>6e\)
and let \(s>24e\) be odd. Such a quartic has a quadratic intermediate
\(R\). Write \(i,b\) for the quadratic breaks of \(R/F,D/R\),
respectively, so \(w=2i+b\), \(i\le2e,\ b\le4e\).
Let \(H/F\) be a ramified quadratic of break \(j\le2e\) with an odd
ordinary arithmetic input of Swan \(B_0-j\), \(B_0\ge4j+1\), at
\(v_H c=-B_0\). We use the odd source input \(\theta\) at
\(v_D\beta=-s\), ordinary on \(U_D^{m_0}\), where
\begin{equation*}
\fitmath{.987\linewidth}{m=(s+1)/2,\quad
 w-6e\le\alpha\le w/2-2e,\quad \alpha\in\mathbf Z,\qquad
 m_0=m-\alpha,\qquad l_0=m-w+\alpha .}
\end{equation*}
In particular either \(\alpha=w-6e\) or
\(\alpha=\lfloor(w-4e)/2\rfloor\) works.
A scalar input of positive height \(h\) and coefficient \(q\) may
also be present if \(h>\max(s/4,B_0/2)\). Otherwise take \(q=0\)
and omit that input. Put
\begin{equation*}
\fitmath{.987\linewidth}{E=D\otimes_F H,\qquad z=\beta+c+q,\qquad
 t=\max(s/4,B_0/2,h)>6e ,}
\end{equation*}
omitting \(h\) when appropriate. The three possible depths are
distinct. We prove the precise quadratic evaluation in \eqref{calc:26} for
the product of the arithmetic inputs pulled back by norm to \(E\).

\proofstep{1}{Ramification and the individual refinements}\hypertarget{proofstep:3756298}{} 

For a field component \(M\) of \(E\) put \(r=e(M/F)\) and
\(w_M=v_M(\mathfrak D_{M/F})-(r-1)\). For normalized trace gains set
\begin{equation}\label{calc:115a}
\fitmath{.86\linewidth}{a_D=w/4,\qquad a_H=j/2,\qquad a_F=0,\qquad
 a_E=w_M/r=a_D+\ell,\qquad 0\le\ell\le a_H/2 .}
\end{equation}
The numbers \(r,a_E\) are the same on both components if \(E\)
splits. To see the bound, \(\ell=0\) when \(M/D\) is trivial or
unramified. Otherwise the break of \(M/D\) is the Swan conductor
of the quadratic character of \(H/F\) restricted to \(D\).
On restriction to \(R\) its break is at most
\(\max(j,2j-i)\), by the upper ramification formula for the
first quadratic extension. This is less than \(b\), since
\(b>6e-2i\ge2e\) and \(2j-i\le4e-i\le6e-2i\).
Thus restriction to \(D\) gives break at most the same bound,
by the first segment of the second inverse Herbrand function.
The resulting break is at most \(2j\). In the ramified case
\(r=8\), so transitivity of differents gives \(\ell\le2j/8=a_H/2\).
The argument includes equal first breaks and the possibility that
a restriction becomes trivial. In particular
\(3e/2<a_D\le2e,\ a_H\le e,\ a_E\le5e/2\).

For each arithmetic input \(K\) write \(\eta_K\) for the
character and \(b_K\) for the coefficient \(\beta,c,q\), respectively.
Its normalized depth is \(t_K=-v_F b_K\). The ordinary and
residual grades are
\begin{equation*}
\fitmath{.987\linewidth}{(m_D,l_D)=(m_0,l_0),\quad
 (m_H,l_H)=((B_0+1)/2,(B_0+1)/2-j),\quad
 (m_F,l_F)=(\lfloor h/2\rfloor+1,\lceil h/2\rceil).}
\end{equation*}
Here and below valuations \(v_F\) on extensions are normalized
by the ground field. Each input admits the refinement
\begin{equation}\label{calc:115b}
\fitmath{.86\linewidth}{\psi_K(b_K y)/\eta_K(1+y)
        =\psi_K(b_K y^2/2-u_K y)
             \qquad(v_K y\ge l_K).}
\end{equation}
For \(D\) the two requirements \(2l_0\ge m_0\) and
\(3l_0\ge s+1-w\) both follow from
\(m-2w+3\alpha\ge w-6e+1>0\). The other inputs have the usual
midpoint inequalities as in \eqref{calc:102d}. Therefore the polar and
ordinary calculation of \eqref{calc:107b} proves \eqref{calc:115b} for the genuine
characters without a logarithmic approximation.

\proofstep{2}{The support of the joint integral}\hypertarget{proofstep:3758549}{} 

We use the common normalized cutoff
\begin{equation*}
\fitmath{.86\linewidth}{A=\max\{a_D-\alpha/4,(a_E+e)/2\},\qquad
 m_E=\lfloor r(t/2-a_E+A)\rfloor+1,\qquad
 L_E=\lceil r(t/2-A)\rceil .}
\end{equation*}
The following elementary bounds will be used with their strict
margins supplied by \(t>6e\):
\begin{equation}\label{calc:115d}
\fitmath{.86\linewidth}{A\le7e/4,\qquad a_E-A\ge\alpha/4,\qquad
 2A-\alpha/4\le3e,\qquad 3A-a_E\le3e .}
\end{equation}
Indeed \(a_D-\alpha/4\le3e/2\) and
\((a_E+e)/2\le7e/4\). For the second inequality use
\(\alpha\le2a_D-2e\).
If \(A\le3e/2\) the last two bounds are immediate from
\(a_E>3e/2\). Otherwise \(A=(a_E+e)/2\),
\(2A-\alpha/4=a_D-\alpha/4+\ell+e\le3e\), and
\(3A-a_E=(a_E+3e)/2\le11e/4\).

It suffices to compute on one field component \(M\), since the
character and the integral on a product are products on the
components. Denote the elementary functions for \(M/K\) by
\(S_i=S_{i,M/K}(x)\), taking \(S_i=0\) above the degree.
If \(v_F x\ge X\), the trace ideal and Newton identities give
\begin{equation}\label{calc:115e}
\fitmath{.86\linewidth}{\begin{aligned}
 v_F S_1&\ge X+a_E-a_K,\\
 v_F S_2&\ge2X+\max(0,a_E-a_K-e),\\
 v_F S_3&\ge3X+a_E-a_K,\qquad v_FS_i\ge iX .
 \end{aligned}}
\end{equation}
Indeed the trace gain is the relative wild different divided by
\(r\), including when the extension has a residue factor. Apply
the trace bound in \(2S_2=S_1^2-\Tr(x^2)\) and
\(3S_3=S_2 S_1-S_1\Tr(x^2)+\Tr(x^3)\).

On grade \(m_E\) put \(X=v_F x>t/2-a_E+A\).
Every \(S_1\) lies in its ordinary ideal, since
\(v_FS_1>t/2+A-a_K\), with \(A\ge a_D-\alpha/4\)
and \(A\ge a_H\). For \(K=D\), order strictly larger than
\(s/8-\alpha/4\) is precisely sufficient for grade \(m_0\).
The term \(S_2\) has order \(>t-a_K\) by
\(2A\ge a_E+e\). For \(S_3\) the required inequality is
\(t/2-2a_E+3A>0\), which follows from the same bound.
For degrees at least four use \(4X>t\), since
\(t-4a_E+4A\ge t-2a_E+2e>0\).
Also \(t-a_K>t/2\) for every input. Thus the norm increments are
ordinary and all terms past the trace disappear in the additive
characters. The product character on \(M\) is ordinary at \(z\)
on grade \(m_E\).

The raw conductor of \(\psi_M\) is \(1-w_M\). Translation by this
ordinary group localizes its normalized Tate factor to the residual
grade \(rt+1-w_M-m_E=L_E\), since \(rt\) and \(w_M\) are integers.
Both grades are positive and \(L_E\le m_E\) since \(2A>a_E\).

\proofstep{3}{All nonlinear norm terms on the residual lattice}\hypertarget{proofstep:3761060}{} 

Now \(X=v_F x\ge t/2-A\). For every input the trace \(S_1\)
reaches the residual grade \(l_K\). For the quartic this follows
from \(X+a_E-a_D\ge s/8-a_D+\alpha/4\) and rounding up in
the odd intrinsic grade. For \(H\) use
\(X+a_E-a_H\ge B_0/4-a_H\), and for \(F\) use
\(X+a_E\ge h/2\).

The second term \(S_2\) reaches the ordinary grade \(m_K\)
even though its additive phase can survive. For \(D\) use
\(2X\ge t-2A>t/2-\alpha/4\)
by \eqref{calc:115d}. For \(H,F\) the crude \(2X>t/2\) suffices when
\(A\le3e/2\). Otherwise use
\(2X+a_E-a_K-e\ge t-2e-a_K>t/2\)
by \(2A=a_E+e\) and \(a_K\le e\).

For the term \(S_3\) and the denominator correction \(S_1S_2\)
we have \(3X+a_E-a_K>t-a_K\) by \eqref{calc:115d}.
Degree four occurs only over \(H,F\). Over \(H\),
\(4X>t-a_H\)
since \(4A-a_H\le6e\). For \(A>3e/2\) this uses
\(2a_E+2e-a_H\le2a_D+2e\le6e\).
Over \(F\) the crude bound suffices for \(A\le3e/2\). Otherwise
write \(T_i=S_{i,M/H}(x)\). The coefficient of degree four in
the successive norms is
\begin{equation*}
\fitmath{.987\linewidth}{S_{4,M/F}=\Tr_H(T_4)+
                     \Tr_H(T_1\bar T_3)+N_H(T_2).}
\end{equation*}
The three orders are bounded below by \(4X\) plus, respectively,
\(a_H,\ 2(a_E-a_H)+a_H,\ 2(a_E-a_H-e)\).
All give order \(>t\), by the preceding inequality for \(a_H\)
and
\(4A-2(a_E-a_H-e)=4e+2a_H\le6e .\)
Finally \(5X>t\) since \(5A\le35e/4<3t/2\).
These bounds prove that all degrees above two are invisible in
the corresponding raw characters. Each such term also reaches its
ordinary ideal, since \(t-a_K>t/2\).

Factor \(N_{M/K}(1+x)\) at \(1+S_1\). The remaining increment
is ordinary, and the denominator changes its second-degree term
only by terms of order at least \(v_F(S_1 S_2)>t-a_K\).
By \eqref{calc:115b} the residual phase from this input is exactly
\begin{equation*}
\fitmath{.987\linewidth}{\begin{aligned}
 \frac{\psi_M(b_Kx)}{\eta_K(N_{M/K}(1+x))}
 &=\psi_K\big(b_K S_1^2/2-u_KS_1-b_K S_2\big)\\
 &=\psi_M(b_K x^2/2-u_K x).
 \end{aligned}}
\end{equation*}
The second equality is an exact trace identity, so it introduces
no additional dyadic loss.

Multiplying and completing the square therefore gives
\begin{equation}\label{calc:115f}
\fitmath{.86\linewidth}{{K_E\left(\prod_K\eta_K\circ N_{E/K},z\right)
       =\gamma_F(Q_{E,z})
          \psi_E\!\left(-\frac{(\sum_K u_K)^2}{2z}\right).
 }}
\end{equation}
Indeed the quadratic phase is trivial on grade \(m_E\), by the
ordinary law and the equality on the residual ideal. Translation
by that grade localizes the full Gaussian to precisely grade \(L_E\),
so the two integrals differ only by a positive normalization before
taking their unit-modulus values. This proves the actual evaluation
in every field component.

\proofstep{4}{Supplementary test factor under a dominant scalar}\hypertarget{proofstep:3763898}{} 

For \(q\ne0\) the same calculation gives
\(K_H(\eta_H(\eta_F\circ N_{H/F}),c+q)=G_H(c+q,u_H+u_F)\).
Indeed \(h>B_0/2\ge2j+1/2\). We use grade \(h+1\) on \(H\) with
residual grade \(h-j\ge l_H\). On grade \(h+1\) the trace has
ground grade \(>h/2\) and the quadratic norm grade \(>h\).
On grade \(h-j\) the trace has grade at least \(\lceil h/2\rceil\)
and the quadratic norm grade \(h-j>h/2\). Their product has
grade \(>h\), so the same denominator calculation proves the
claim. This verifies the additional factor before applying
the fourth-power identity.

\proofstep{5}{Uniform odd-Swan theorem in mixed characteristic}\hypertarget{proofstep:3764521}{} 

The inverse and the scalar and unramified tests are proved in \eqref{calc:112a}--\eqref{calc:114a}. The earlier induction theorem at odd Swan \(s>16e\) ensures exhaustion on the Weil side. Every odd compact presentation has a totally ramified quartic field on the compact side. It remains to justify exhaustion of the rank-two tests.

\noindent\(\bullet\)\enspace For a ramified quadratic core of odd Swan \(B_0\ge4j+1\) the common inducing field and coefficient exist as before \eqref{calc:18}. If \(w\le6e\) use the conclusion following \eqref{calc:112g}. Otherwise choose the adapted coefficient of \eqref{calc:113a}--\eqref{calc:114a} with \(\alpha=\lfloor(w-4e)/2\rfloor\). The quotient \eqref{calc:108b} and the genuine scalar prescriptions apply, and \eqref{calc:115f} is exactly \eqref{calc:108e}. The adapted offset satisfies the original condition \eqref{calc:32} at grade \(m\). The formal variation proof \eqref{calc:108f}--\eqref{calc:108m} applies on that full set of offsets, because it is a calculation of Gaussian expressions using \eqref{calc:32}, with the exact presentations, irrespective of which offsets are realized by adapted labels. Equation \eqref{calc:109i} therefore proves the sign. Absorb a scalar below the core into its odd test, move a scalar above the core but below the quartic to the source by \eqref{calc:114a}, and use the dominant-scalar calculation otherwise. No gap is excluded.

\noindent\(\bullet\)\enspace The remaining twist-minimal cores have odd Swan \(b_0\le8e-1\), since a primitive core has \(b_0\le6e-1\) and the remaining ramified inductions have \(b_0\le4j-1\). Thus \(3b_0<s\). Write \(t_0=b_0/2,\ k=\max(s/4,h)\). For \(2t_0\le k\) use the two-scalar calculation following
\eqref{calc:110f}. Indeed \(k>6e\) is above the last permutation
break, which is at most \(4e\). In the complementary range
both orders of the scalar and quartic depths satisfy
\begin{equation*}
\fitmath{.987\linewidth}{2t_0>k\ge s/4>6e,\qquad t_0>3e,
                    \qquad 2k>3t_0 .}
\end{equation*}
The proof of \eqref{calc:110f}--\eqref{calc:110g} applies to a tower: \(t_0>i\) and \(2t_0-i>4e\ge b\), where here \(b\) denotes the second tower break. These replace the two uses of \(s>6w\) in that argument. The line at \(\beta+q\) is ordinary on grade
\(\lceil2k\rceil\), by \eqref{calc:112b} and the input ordinary
law. For \(h<s/4\) this is grade \(m\) and \(2m>4h\).
For \(h>s/4\) use the strict gain in the second minor at
grade \(2h\). The last grade \(4k-w\) is at least
\(\lceil2k\rceil\). The high-scalar inequality, both restriction errors, and the change to the true midpoint use only \(2k>3t_0,\ w>0\) thereafter. For a primitive field use \eqref{calc:19} with the tame odd-degree restriction there: \(t_0>3e>w/3\) places the test strictly beyond the two scaled breaks \(rw/3\). The same estimates in \eqref{calc:19} use \(2k>3t_0,\ 2k>w\); odd-degree descent of the relative sign is unchanged. This proves the signed identity for every such translate.

The conductor exponents and Euler factors agree by the strict depth orders. Reducible tests and the usual special factors follow by multiplicativity and the matched scalar data. Lower odd minima and the other inertia families still require their own arguments.
\end{proof}

\subsection{The companion polynomial and the norm phase}

\begin{lemma}[Companion-polynomial adaptation and precision]\label{calcs:D1.65}
Let \(d=2\) or \(4\), let \(s>0\) be odd, and put \(m=(s+1)/2\). In comparing presentations fix one sign $\epsilon\in\{1,-1\}$
and one $\lambda\in F^\times$ with $d v_F(\lambda)-\epsilon s=1$,
and take the polynomial of $x=\lambda\beta^\epsilon$ throughout.
For every cap \(0\le A<m\), an ordinary compact class admits a presentation whose field law has shift \(\min(A,\lfloor w/2\rfloor)\), for its resulting polynomial. Two presentations of the same class with shift \(a<m\) have polynomial agreement of weight at least \(m+a+d\); conversely a change of that weight preserves the transported shift.
\end{lemma}
\begin{proof}
\proofstep{1}{Ordinary compact presentations and shifts}\hypertarget{proofstep:3768678}{}  For the ordinary compact presentations the following one lemma suffices in either characteristic. It does not require a bound involving the absolute ramification index. Let \(d=2,4\), let \(s>0\) be odd, \(m=(s+1)/2\), and normalize the additive character to conductor ideal \(\pp_F\). Write \(D=F[\beta]\), \(v_D\beta=-s\), \(x=\lambda\beta^\epsilon\) of valuation one, \(\lambda\in F^\times,\ \epsilon=\pm1\). Put \(p=p_x,\ w=v_Dp'(x)-(d-1)\), allowing infinity for a zero derivative in the compact calculation alone. We use an extended character on \(D^\times(1+\frP^m)\) with ordinary matrix character at \(\beta\). Say that it has shift \(a\) when the ordinary field law holds on \(U_D^{m-a}\).

\noindent\(\bullet\)\enspace For any cap \(0\le A<m\) there is a presentation with shift \(\min(A,\lfloor w/2\rfloor)\) for its resulting polynomial.

\noindent\(\bullet\)\enspace If two presentations of the same class have shift \(a<m\), their polynomials agree in weight at least \(m+a+d\). Conversely a polynomial change of that weight preserves the shift of the transported character. The weight gives \(X\) weight one and ground coefficients weight \(d v_F\).

Indeed the intersection argument preceding \eqref{calc:111c} gives a common chain without any separation bound. The common approximant scaled or inverted to grade one is Eisenstein, and its stable lattices form just that chain. The two uniformizer matrices differ in grade \(m+1\). Identifying the cyclic vectors of grade zero by a field unit, their power bases differ by \(1+\frP^m\), by telescoping. Thus in companion coordinates the characters agree and the polynomials agree in weight \(m+d\). This also proves fixed-coefficient separation without using scalar tests.

Suppose the current shift is \(a\). For \(a\le b<m,\ 2b\le m+a\), perturb the last column by \(v\in\pp_D^{m+a+d}\). With \(\ell\) the last-coordinate functional and \(z\in\pp_D^{m-b}\), the ratio new to old of the discrepancies from the ordinary law on \(1+z\) in the two power bases is
\(\psi_F(-\ell(\epsilon\beta x^{-1}vz)).\)
In fact the uniformizer matrix changes by \(v\ell\), of grade at least \(m+a+1\). The two discarded products in \eqref{calc:116d} have grades at least \(1+2a+m-b,\ 1+m+a-2b\). The inverse remainder before multiplication by \(z\) has grade at least \(1+2a\). Taking the trace of the linear term proves the formula. The annihilator in \(v\) at grade \(i\) is exactly grade \(s+1+d-i\), since the largest fractional ideal killed by \(\psi_F\ell\) is \(\pp_D^d\), as seen on \(x^{d-1}\OO_F\). This argument works also for a zero derivative.

For existence take \(b=\min(A,\lfloor w/2\rfloor,\lfloor(m+a)/2\rfloor)\) starting at \(a=0\). The discrepancy is additive on grade \(m-b\) and trivial at \(m-a\). Indeed the product of two increments reaches \(m-a\), where the ordinary law holds, and its phase is trivial by \(2(m-b)>s-w\). Here \(\Tr_{D/F}(y)=\ell(p'(x)y)\) by the monic coefficient identity, also valid for inseparable polynomials. The annihilator calculation realizes every discrepancy on this quotient, with kernel of grade \(m+b+d\). Cancel it. The new derivative preserves \(w\) below \(m+a\) and preserves the bound \(w\ge m+a\) otherwise, by distinct valuation residues of the derivative terms. In particular the new \(w\) is at least \(2b\). Recompute after each change. The shift strictly increases until the asserted target is reached. For comparison take \(b=\min(a_{\rm target},\lfloor(m+a)/2\rfloor)\) starting at zero. Both discrepancies are already trivial, so the same pairing increases the known precision from \(m+a+d\) to \(m+b+d\) at every step. This direction needs no different hypothesis. Taking \(a=b=a_{\rm target}\) proves the converse.

For \eqref{calc:140c} take the ground field \(P\), \(s=S\) in the lemma, and \(A=\lfloor j/2\rfloor\). Since \(m>j\), the condition \(l>j\) persists, and \(m+\lfloor j/2\rfloor>2j\) follows from \(S>3j\) and parity. For \eqref{calc:238c} take \(A=n-L\). In the final quartic \(w\ge3u\), so the required shift follows. The argument of \eqref{calc:140h} now recovers the strict pair or the equal increments whenever the excess exceeds \(4u\). Indeed at distance of grade \(>1+u\) the close set is a singleton or a full closest pair. Its stabilizer contains the stabilizer of the second uniformizer, and the two distant factors in the pair case contribute exactly \(2+2u\). In a biquadratic field with increments \(u,u,l\) the other two intermediate breaks are \((u+l)/2\) by different transitivity. Thus ordering the two least increments selects the same intermediate. Relative precision \(m+\lfloor j/2\rfloor+2>2j+2\) preserves the strict inequality on the relative break. No identification of inducing labels follows from the polynomial comparison alone. The boundary of equality in the excess is reserved for the separate single-break argument.
\end{proof}

\begin{lemma}[Adaptation of the quartic companion polynomial]\label{calcs:D1.66}
At odd \(s>16e\), a quartic compact presentation can be adapted by changing its companion polynomial so that the field character is ordinary at the earlier permitted grade, while the ordinary matrix group remains unchanged. The transport is compatible with isomorphic presentations. This compact adaptation alone does not lower the scalar or quadratic comparison threshold.
\end{lemma}
\begin{proof}
Let \(s>16e\) be odd, and let \(D/F\) be a totally ramified quartic defining a compact presentation at \(\beta\), with \(v_D\beta=-s\) and \(w=v_D(\mathfrak D_{D/F})-3\le8e\). Put \(m=(s+1)/2\). Let
\begin{equation}\label{calc:116a}
\fitmath{.86\linewidth}{0\le\alpha\le\lfloor w/2\rfloor,\qquad m_0=m-\alpha.}
\end{equation}
The ordinary matrix group remains \(1+\frP^m\). A presentation is adapted at \(\alpha\) if the restriction of its label to the field is ordinary at its defining coefficient on \(U_D^{m_0}\).

Every odd compact class has an adapted presentation at this precision. The field can change in the construction, but \(w\) stays fixed. For two adapted presentations of an isomorphic compact induction the normalized uniformizer polynomials agree to weight \(m+\alpha+4\), with weight one on \(X\) and \(4v_F\) on ground coefficients. Thus whenever \(m+\alpha-w>\max b_{ij}\), their fields identify and their coefficients differ relatively by grade at least \(m+\alpha-w\). In particular this strict separation holds throughout \(s>16e\) for the choice \(\alpha=\lfloor w/2\rfloor\).

\proofstep{1}{Altering only the last column}\hypertarget{proofstep:3775306}{} 

Choose \(\epsilon=\pm1,\ k\in\mathbf Z\) with \(4k-\epsilon s=1\). Write \(a=\varpi_F^k\beta^\epsilon,\ p=p_a\), and use the basis \(1,a,a^2,a^3\) of the regular module of \(D\). Let \(A=M_a\) denote multiplication by \(a\), and let \(l(x)\) be the last coordinate of a vector \(x\). Given any \(v\in\pp_D^{m+4}\), write \(v=V(a)\) with \(\deg V\le3\), and put
\begin{equation}\label{calc:116b}
\fitmath{.86\linewidth}{\widetilde A=A+v l,\qquad \widetilde p=p-V .}
\end{equation}
The matrix \(\widetilde A\) is the companion of the Eisenstein polynomial \(\widetilde p\), defining a field \(\widetilde D\) with uniformizer \(\widetilde a\) on the same chain. The wild different remains \(w\). Indeed the nonzero terms of \(p'(a)\) have distinct grades modulo four, their minimum is \(3+w\), and all terms of \(V'(\widetilde a)\) have grade \(\ge m+3>3+w\). The valuation basis gives the same minimum for \(p'(\widetilde a)\).

Let \(B=M_\beta\), and \(\widetilde B\) the multiplication matrix at \(\widetilde\beta\) defined by \(\widetilde a=\varpi_F^k\widetilde\beta^\epsilon\). Then
\begin{equation}\label{calc:116c}
\fitmath{.86\linewidth}{\widetilde A-A\in\frP^{m+1},\qquad
 \widetilde B-B\in\frP^{1-m},\qquad
 Y(\widetilde A)-Y(A)\in\frP^{n+m}
                       \quad\big(v_DY(a)=n,\ \deg Y\le3\big).}
\end{equation}
These follow by telescoping, with distinct grades for the nonzero terms of \(Y(a)\). In particular corresponding nonzero elements of the two fields differ relatively by a matrix of grade at least \(m\), so their extended compact subgroups are literally equal. The ordinary matrix characters agree by the second bound. Restrict the given extended character to \(\widetilde D^\times\) to obtain its genuine new label \(\widetilde\Lambda\). The full extended character, and hence its compact induction, have not changed.

\proofstep{2}{The discrepancy is a perfect additive pairing}\hypertarget{proofstep:3777224}{} 

For \(y=Y(a)\in\pp_D^{m_0}\), put \(X=1+M_y\) and \(\widetilde X=1+Y(\widetilde A)\). The old discrepancy on this group is
\(\mathcal E(y)=\Lambda(1+y)\psi_D(-\beta y).\)
It is additive in \(y\) since \(2m_0\ge s+1-w\), and is trivial on \(\pp_D^m\). Indeed the label has Swan \(s-w\), by its ordinary law on grade \(m\) and \(s-w\ge m\). The new discrepancy at \(\widetilde y=Y(\widetilde a)\) satisfies
\begin{equation}\label{calc:116d}
\fitmath{.86\linewidth}{\frac{\widetilde{\mathcal E}(\widetilde y)}{\mathcal E(y)}
         =\psi_F\big(-\tr((\widetilde B-B)M_y)\big).}
\end{equation}
To check this, the character ratio at \(\widetilde X,X\) is
\(\psi_F(\tr(B(\widetilde X-X)X^{-1}))\).
After taking out the two ordinary additive phases the discarded products contain either
\((\widetilde B-B)(\widetilde X-X)\) or \(B(\widetilde X-X)(X^{-1}-1)\).
Their chain orders are at least \(1+n\) and \(1-m+2n\), both positive because \(m> w\ge2\alpha\). A positive chain order gives a matrix trace in \(\pp_F\) by the valuation basis. This proves \eqref{calc:116d}.

Put
\begin{equation*}
\fitmath{.987\linewidth}{b=
 \begin{cases}
 \varpi_F^{-k},&\epsilon=1,\\
 -\varpi_F^k a^{-2},&\epsilon=-1 .
 \end{cases}
 \qquad v_D b=-s-1 .}
\end{equation*}
The trace in \eqref{calc:116d} is congruent modulo \(\pp_F\) to
\begin{equation}\label{calc:116e}
\fitmath{.86\linewidth}{l(bvy)=\Tr_{D/F}(bvy/p'(a)).}
\end{equation}
Indeed for \(\epsilon=1\) this is the trace of a rank-one update. For \(\epsilon=-1\) expand the inverse of \(A+v l\) to first order. The error after scaling by \(\varpi_F^k\) has order at least \(-s+2m=1\), and cyclicity gives the same rank-one formula with the displayed \(b\). The last-coordinate formula is the monic coefficient functional in degree four.

The functional \(\psi_F(l(bvy))\) as \(v\) varies in \(\pp_D^{m+4}\) gives exactly every character of \(\pp_D^{m_0}/\pp_D^m\), with kernel \(\pp_D^{m+\alpha+4}\) in the variable \(v\). In fact the annihilator of \(\pp_D^i\) under \(\psi_D\) is \(\pp_D^{1-w-i}\), and \(v_D(b/p'(a))=-s-4-w\). Thus the annihilator in the variable \(v\) is exactly grade \(s+5-i\). Taking \(i=m,m_0\) gives the two asserted grades. Choose \(v\) representing \(\mathcal E\). Now \eqref{calc:116d}--\eqref{calc:116e} give \(\widetilde{\mathcal E}=1\) on the entire new grade \(m_0\), proving existence in one step.

\proofstep{3}{Intrinsic precision of the adapted polynomial}\hypertarget{proofstep:3779781}{} 

For two isomorphic compact inductions the common-chain argument of \eqref{calc:111c}, up to and including \(v_{D'}(p(a'))\ge m+4\), uses no separation estimate. The valuation basis for \(a'\) therefore gives weight at least \(m+4\) for \(p-p_{a'}\). In particular the wild differents coincide by \eqref{calc:116b}. Put the two fields in their respective power bases on the same chain. The second polynomial is exactly \eqref{calc:116b} for \(v=(p-p_{a'})(a)\). By \eqref{calc:116c} the first extended character is an ordinary type at the second coefficient on the same group. Its new field label is the second label already by the
common-chain argument of Lemma~\ref{calcs:D1.65}. Indeed, after
intertwining, choose the same cyclic vector of grade zero.
The two vectors of any given power \(i\) differ by grade at
least \(m+i\), by telescoping for \(0\le i\le3\). The resulting
basis change belongs to \(1+\frP^m\), so conjugation by it fixes
the second extended character. The two groups in companion
coordinates coincide by \eqref{calc:116c}, and agreement on
their intersection is agreement everywhere. Both original presentations are adapted. Equations \eqref{calc:116d}--\eqref{calc:116e} force \(v\in\pp_D^{m+\alpha+4}\), proving the claimed improvement without assuming an identification of the fields.

We now apply nearest-root comparison as in \eqref{calc:111c} to this stronger bound. For \(\alpha=\lfloor w/2\rfloor\),
\(m+\alpha-w=m-\lceil w/2\rceil>4e\ge\max b_{ij}.\)
The last inequality follows from the two tower breaks or the primitive formula \(b_{ij}=w/3\). Krasner's lemma gives the field identification and the asserted coefficient precision. In particular it is legitimate to apply this step even when \(m-w\) by itself equals or falls below a conjugate distance.

At the weaker precision \(\alpha=\max(0,\lfloor(w-4e)/2\rfloor)\), the same strict separation holds whenever \(s>20e\): indeed \(w-\alpha\le6e\) and \(m\ge10e+1\). Conversely if two coefficients in one field differ relatively by grade \(m+\alpha-w>\max b_{ij}\) or higher, the other conjugate distances are unchanged. Thus the two polynomials differ in weight at least \(m+\alpha+4\), and \eqref{calc:116d}--\eqref{calc:116e} show that transporting an adapted compact character to the second power basis preserves the adapted law.

This proves the compact assertion. It does not by itself lower the scalar or rank-two comparison threshold. Below the range of \eqref{calc:114a}, \(4L>4h\) in \eqref{calc:114c} can fail. The term \(tN_{D/F}x\) on the residual lattice then needs to be retained in the scalar integral.
\end{proof}

\begin{lemma}[The quartic norm phase at a fixed adapted coefficient]\label{calcs:D1.67}
For \(6e<w\le8e\), odd \(s>20e\), and an arithmetic character ordinary at the fixed adapted coefficient, the stationary scalar factor is the formal Gaussian factor multiplied by an explicit quartic norm phase. This supplementary phase is independent of the scalar offset and the dual representatives, at either parity of the different.
\end{lemma}
\begin{proof}
Suppose \(6e<w\le8e\), with \(w\) the wild different of the
totally ramified quartic \(D/F\). Fix an odd \(s>20e\) and use
\begin{equation*}
\fitmath{.987\linewidth}{g=w-4e,\qquad \alpha=\lfloor g/2\rfloor,\qquad
 m=(s+1)/2,\quad m_0=m-\alpha,\quad l_0=m+\alpha-w.}
\end{equation*}
Let the arithmetic character \(\theta\) be ordinary at \(\beta\) of
\(D\)-grade \(-s\) on \(U_D^{m_0}\). This computation uses the
adapted ordinary group, with no assumption about an earlier
ordinary group for \(\theta\). Put \(P(X)=N_{D/F}(X-\beta)\).
The endpoint character prescription of \eqref{calc:107c} is modified by
one explicit factor at each scalar \(t\).

\proofstep{1}{The residual phase}\hypertarget{proofstep:3783201}{} 

As in \eqref{calc:114a} let
\begin{equation*}
\fitmath{.987\linewidth}{Q_\theta(x)=\psi_D(\beta x)/\theta(1+x)
            =\psi_D(\beta x^2/2-u_Dx)
                    \quad(v_Dx\ge l_0).}
\end{equation*}
This holds since
\(2l_0-m_0=3l_0-(s+1-w)=m+3\alpha-2w\ge0 .\)
Indeed \(2w-3\alpha\le10e+1\), with the largest value at
\(w=8e-1\). Retain the estimates
\begin{equation}\label{calc:117a}
\fitmath{.86\linewidth}{\begin{aligned}
 v_D\Tr x&\ge v_D x+w,&
 v_De_2(x)&\ge2v_Dx+g,\\
 v_De_3(x)&\ge3v_Dx+w,& v_DNx&=4v_Dx .
 \end{aligned}}
\end{equation}
The middle bounds follow from the second and third Newton identities.

Take a ground scalar \(t\ne0\), \(h=-v_Ft\), and
\(N=\max(s,4h)\). We use the ordinary and residual groups of \eqref{calc:114a},
with respective grades $I,L$ given by
\begin{equation}\label{calc:117b}
\fitmath{.86\linewidth}{(I,L)=
 \begin{cases}
 (m_0,l_0),&4h<s,\\
 (2h+1-\alpha,\,2h+\alpha-w),&4h>s.
 \end{cases}}
\end{equation}
In the upper case \(2h\ge m\) and \(L\ge l_0\).
The ordinary norm calculation still holds, since for its grade \(I\)
we have \(I+w>2h,\ 2I+g>4h\). The higher terms there have order
\(>4h\) in \(D\)-grades as well. On the residual lattice
\begin{equation}\label{calc:117c}
\fitmath{.86\linewidth}{L+w>2h,\qquad 2L+g>2h,\qquad 3L+w>4h,\qquad 4L>2h .}
\end{equation}
For the cubic bound use \(3l_0+w-s=m+3\alpha-2w+1>0\)
below the source depth. Above it,
$2h\ge m\ge10e+1$ and $2h$ is even, so
$2h\ge10e+2>2w-3\alpha$.
For the second bound, \(2L+g\ge N-8e-1\), and \(N>20e\).
For the last bound put \(T=\lceil w/2\rceil+2e=w-\alpha\le6e\).
Then \(L=\lceil N/2\rceil-T\) and \(4L\ge2N-24e>N/2\).

In particular the entire norm increment is in the scalar ordinary
group. Its degree-three term is killed. The degree-four term must
be retained. If \(u_t\) is the scalar offset of \eqref{calc:32}, trace
duality gives the exact phase on \(\pp_D^L\)
\begin{equation}\label{calc:117d}
\fitmath{.86\linewidth}{\begin{aligned}
 Q_\theta(x)\psi_F(-t e_2(x)-t N x)
   &=\Psi_t(x)\,\psi_F(-t N x),\\
 \Psi_t(x)&=\psi_D\big((\beta+t)x^2/2-(u_D+u_t)x\big).
 \end{aligned}}
\end{equation}
Here the trace at \(x\) is in the scalar ordinary ideal by \eqref{calc:117c},
so its offset accounts for the trace square. Both sides are one
on the ordinary subgroup of \eqref{calc:117b}. The normalized Gaussian for
\(\Psi_t\) alone on this residual group is exactly
\(G_D(\beta+t,u_D+u_t)\) by localization at that same ordinary
subgroup. These statements also hold for formal nonpositive
heights, with the scalar phase trivial. At \(t=0\) use the
source phase alone.

\proofstep{2}{The coset on which the norm survives}\hypertarget{proofstep:3785831}{} 

For each integer \(b\) write
\begin{equation*}
\fitmath{.987\linewidth}{J_b=\lfloor(b-w)/2\rfloor+1,\qquad
      L_b'=\lceil(b-w)/2\rceil .}
\end{equation*}
The restriction of \(Q_\theta\) to \(\pp_D^{J_s}\) is
additive, as \(2J_s-s\ge1-w\). Choose \(d_0\in D\) such that
\begin{equation*}
\fitmath{.987\linewidth}{Q_\theta(y)=\psi_D(-d_0y)\quad(v_D y\ge J_s).}
\end{equation*}
This restriction is defined since \(J_s\ge l_0\), and is trivial
on \(\pp_D^{m_0}\), so
\begin{equation}\label{calc:117e}
\fitmath{.86\linewidth}{v_D d_0\ge1-w-m_0=-s+l_0 .}
\end{equation}
For each \(t\ne0\) choose \(d(t)\in D\) by additive duality on
the indicated fractional ideal:
\begin{equation}\label{calc:117f}
\fitmath{.86\linewidth}{\psi_D(d(t)y)=\psi_F(t e_2(y))=\psi_D(-t y^2/2)
                           \qquad (v_Dy\ge J_{4h}).}
\end{equation}
Indeed the ground trace-square term has \(D\)-grade at least
\(-4h+2J_{4h}+2w-4e>0\), and the quadratic character on
the right has trivial polar there. It is one on grade
\(J_{4h}+2e\). With \(H_0=\lfloor w/2\rfloor+2e\), this means
\(v_D d(t)\ge-2h-H_0 .\)
On grade \(J_N\) we have
\(\Psi_t(y)=\psi_D(-(d_0+d(t))y)\).
The polar annihilator for \(J_N\) has grade \(L_N'\).
Thus translations by grade \(J_N\) localize the Gaussian to
\begin{equation}\label{calc:117g}
\fitmath{.86\linewidth}{x_t+\pp_D^{L_N'},\qquad
                 x_t=\frac{d_0+d(t)}{\beta+t}.}
\end{equation}
This lies in \(\pp_D^L\), since \eqref{calc:117e}--\eqref{calc:117f} give
\(v_D(d_0+d(t))\ge r_0=-\lfloor N/2\rfloor-T\) and \(r_0+N=L\).
Both \(J_N,L_N'\) are at least \(L\), and \(J_N\ge L_N'\).

The norm phase is constant on every coset of grade \(L_N'\)
inside the residual lattice. For \(v_D x\ge L,\ v_D y\ge L_N'\)
expand \(N(x+y)-Nx\) as \(Nx\) times the four homogeneous terms
in \(y/x\), treating \(x=0\) directly. By \eqref{calc:117a} the four lower
bounds are
\begin{equation*}
\fitmath{.987\linewidth}{3L+L_N'+w,\quad 2L+2L_N'+g,\quad L+3L_N'+w,\quad 4L_N' .}
\end{equation*}
They are all \(>4h\). The first and third follow from \eqref{calc:117c} and \(L_N'\ge L\).
For the second use \(2L+2L_N'+g\ge 2N-2T-4e>N\)
and for the fourth \(4L_N'\ge2N-2w>N\).
Thus the same translations localize the full phase to \eqref{calc:117g},
where its quotient by the Gaussian is constant. In particular
the genuine normalized Tate factor at \(\beta+t\) is exactly
\begin{equation}\label{calc:117h}
\fitmath{.86\linewidth}{G_D(\beta+t,u_D+u_t)
       \ \psi_F\!\left(-\frac{t\,N_D(d_0+d(t))}{P(-t)}\right).}
\end{equation}
On the upper branch the denominator in \eqref{calc:107c} is the ground factor \(G_F(t,u_t)^4\). The formula \eqref{calc:117h} evaluates the
numerator. There is no second quartic norm term from that ground
denominator.

\proofstep{3}{Square-root approximation and the dual coefficient norm}\hypertarget{proofstep:3788657}{} 

Put
\begin{equation*}
\fitmath{.987\linewidth}{k_0=T-5e=\lceil w/2\rceil-3e,\qquad
             1\le k_0\le e,\qquad k_0\le\lceil g/4\rceil .}
\end{equation*}
For any integer \(r\) and \(x,y\in\pp_D^r\),
\begin{equation}\label{calc:117i}
\fitmath{.86\linewidth}{Nx+Ny\equiv N(x+y)\pmod{\pp_F^{r+k_0}}.}
\end{equation}
Indeed the three mixed terms have \(D\)-grade at least
\(4r+\min(w,g)\) by \eqref{calc:117a}. As a consequence, replacing an
argument of grade at least \(r\) by one congruent modulo grade
\(r+k_0\) leaves its norm unchanged at the precision of \eqref{calc:117i}.

Choose any uniformizer \(a\) of \(D\) and put
\(\pi=-N_D a\). Its Eisenstein equation gives
\(a^4/\pi\in 1+\pp_D^g .\)
In detail \(\Tr a,\ e_2(a),\ e_3(a)\) satisfy \eqref{calc:117a},
so all the nonconstant terms other than \(a^4\) in that equation
have grade at least \(4+g\). Write the Teichm\"uller expansion
\(t=\sum_{i\ge-h}[t_i]\pi^i\), and put
\begin{equation*}
\fitmath{.987\linewidth}{b_t=\sum_{i\ge-h}[\sqrt{t_i}]a^{2i}.}
\end{equation*}
Then \(v_D b_t=-2h\) and \(b_t^2/t\in1+\pp_D^g\).
This uses \(g\le4e\) for the doubled cross terms and holds for
negative exponents as well. Also
\begin{equation}\label{calc:117j}
\fitmath{.86\linewidth}{N_D b_t\equiv t^2
                       \pmod{\pp_F^{-2h+k_0}} .}
\end{equation}
By \eqref{calc:117i} the norm is the sum of the individual norms at this
precision, and \(N_D([\sqrt{t_i}]a^{2i})=[t_i]^2\pi^{2i}\).
The mixed terms of \(t^2\) vanish since \(k_0\le e\).
The sums may be truncated at any fixed precision.

Choose \(d(1)\) by \eqref{calc:117f} once and for all. On
\(v_D y\ge J_{4h}=J_0+2h\), the product \(b_t y\) has grade
at least \(J_0\). Hence \(d(t)-b_t d(1)\) represents the additive
character \(\psi_D(-(t-b_t^2)y^2/2)\) there. This character is
trivial on the deeper grade \(J_{4h}+2e-\alpha\), since
\begin{equation*}
\fitmath{.987\linewidth}{-4h+g+2(J_{4h}+2e-\alpha)-4e
                  \ge 1-w+g-2\alpha\ge1-w.}
\end{equation*}
Duality gives
\(v_D(d(t)-b_t d(1))\ge-2h-H_0+\alpha .\)
Since \(\alpha\ge k_0\), \eqref{calc:117i} and \eqref{calc:117j} imply
\begin{equation*}
\fitmath{.987\linewidth}{N_D d(t)\equiv t^2 N_D d(1)
                  \pmod{\pp_F^{-2h-H_0+k_0}} .}
\end{equation*}
Together with \eqref{calc:117e} and one further application of \eqref{calc:117i} at
\(r=r_0\) this yields
\begin{equation*}
\fitmath{.987\linewidth}{N_D(d_0+d(t))\equiv A+C t^2\pmod{\pp_F^{r_0+k_0}},
 \qquad A=N_D d_0,\quad C=N_D d(1).}
\end{equation*}
The stated precision is sufficient, since
\begin{equation*}
\fitmath{.987\linewidth}{v_F(t/P(-t))+r_0+k_0
       =\lceil N/2\rceil-h-5e\ge1 .}
\end{equation*}
Indeed for \(4h>s\) one has \(h\ge5e+1\) and otherwise
\(\lceil s/2\rceil-h\ge5e+1\).

Consequently the exact additional multiplier on the scalar endpoint
in \eqref{calc:107c}, for a single fixed pair \(A,C\), is
\begin{equation*}
\fitmath{.86\linewidth}{{\qquad
        \delta(t)=\psi_F\!\left(-\frac{A t+C t^3}{P(-t)}\right),
     \quad v_F A\ge-s+l_0,\quad v_F C\ge-H_0 .
 \qquad}}
\end{equation*}
It is one at zero and at nonpositive scalar heights. The scalar
offset \(u_t\) has no effect on this correction. The norm
calculation is valid for any dual representatives in \eqref{calc:117e}--\eqref{calc:117f}
and at both parities of the intrinsic different. This is the actual
stationary statement for a fixed adapted arithmetic coefficient.
\end{proof}

\subsection{Multiplicativity and the remaining quadratic tests}

\begin{proposition}[Multiplicativity of the supplementary quartic phase]\label{calcs:D1.68}
At odd \(s>20e\), the supplementary quartic phase on scalar endpoints extends to a field character in the adapted construction. Combined with the formal Gaussian correction, it gives the signed scalar comparison and the unramified quadratic norm compatibility, including the range \(5e<w\le6e\) without a supplement.
Thus over every dyadic field the construction gives a bijection
between rank-four supercuspidal and irreducible Weil classes of odd
minimum Swan conductor \(s>20e\), preserving the determinant, all
scalar factors and all tests induced from the unramified quadratic
extension.
\end{proposition}
\begin{proof}
Assume \(s>20e\) odd, \(6e<w\le8e\); the argument without a supplement for \(5e<w\le6e\) is detailed below. We use \eqref{calc:114a}, \eqref{calc:116a}, so \(g=w-4e,\ \alpha=\lfloor g/2\rfloor\ge1\), \(l_0=m+\alpha-w\), \(W_0=w-2\alpha\in\{4e,4e+1\}\). The following argument uses the residual computation above in precisely the form
\begin{equation}\label{calc:118a}
\fitmath{.86\linewidth}{M_\beta(\theta)(\beta+t)=r_0(\beta+t)\,\delta(t),\qquad
 \delta(t)=\psi_F\!\left(-\frac{At+Ct^3}{P(-t)}\right),}
\end{equation}
where \(P(X)=N_D(X-\beta)\), \(r_0\) is the formal value in \eqref{calc:107c} with the arithmetic refinement, \(A=N_Dd_0,\ C=N_Dd_1\). Put \(B_*=(w+4e)/2\). The coefficient bounds needed are
\(v_D d_0\ge-s/2-B_*,\qquad v_Dd_1\ge-B_* .\)
Here \(d_1=d(1)\) of \eqref{calc:117f}.

In the valuation of \(D\), \(v_D A\ge-2s-4B_*,\ v_D C\ge-4B_*\). Set
\begin{equation*}
\fitmath{.987\linewidth}{a=\frac{A\beta+C\beta^3}{P'(\beta)},\qquad
       v_Da\ge-4B_*-w .}
\end{equation*}
Partial fractions give
\begin{equation}\label{calc:118b}
\fitmath{.86\linewidth}{\delta(t)=\psi_D(-a/(\beta+t)).}
\end{equation}
Indeed the residue of \((At+Ct^3)/P(-t)\) at \(t=-\beta_i\) is \((A\beta_i+C\beta_i^3)/P'(\beta_i)\). For every exact relation \(f(\beta)=1\) in \eqref{calc:107e} the product of the supplementary phases therefore has exponent \(-aT_0/\beta\), with \(T_0=\beta f'(\beta)\) of grade at least \(w\) by \eqref{calc:107f}. The trace has grade at least
\(s-4B_*+w=s-w-8e>0 .\)
Thus \(\delta\) extends to a character on the generated subgroup with trivial ground restriction. It is one at zero shift, by \eqref{calc:118a}. This argument uses the entire exact relation; equality of determinants alone would not give it.

\proofstep{1}{Common Fourier sum for both scalar orders}\hypertarget{proofstep:3794424}{} 

In this paragraph \(L\) denotes a quotient, distinct from the integer in \eqref{calc:117b}. The formal Gaussian part \(r_0\) has the exact relations of \eqref{calc:107e}--\eqref{calc:107o} by the formal offset argument of \eqref{calc:114c}. We compute the upper unit values by Fourier inversion on
the same quotient as the lower values. Put \(L=\pp_D^{l_0}/\pp_D^{m_0}\), with arithmetic refinement \(Q=Q_\theta\). Its polar is perfect and \(l_0+m_0=s+1-w\). For \(v_D(t/\beta)>0\), respectively \(v_D(u\beta)>0\), the formal values satisfy
\begin{equation}\label{calc:118c}
\fitmath{.86\linewidth}{\begin{aligned}
 r_0(1+t/\beta)
  &=\frac{\sum_{x\in L}Q(x)\psi_F(-t e_2(x))}
          {\sum_{x\in L}Q(x)},\\
 r_0(1+u\beta)
  &=\frac{\sum_{y\in L}Q(y)^{-1}\psi_F(u e_2(\beta y))}
          {\sum_{y\in L}Q(y)^{-1}} .
 \end{aligned}}
\end{equation}
Here the first line means division by \(r_0(\beta)\), and the second means division by \(\Delta_D(t)\) at \(t=1/u\). The first is the localized formal Gaussian since \(l_0+w>2h\). For the second, by \eqref{calc:35} the normalized value is the ratio of the two formal Gaussians on \(D\), with and without \(Q\), at the upper scalar. Both localize on grade \(L'=2h+\alpha-w\ge l_0\) by translation at grade \(2h+1-\alpha\); the scalar phase there is \(P_t(x)=\psi_F(-t e_2(x))\). Its polar is \(\psi_D(txy)\) there since \(L'+w>2h\).

By translating \(y\) in the denominator on the second line,
\begin{equation*}
\fitmath{.987\linewidth}{Q(x)=\frac{\sum_{y\in L}Q(y)^{-1}\psi_D(-\beta xy)}
                   {\sum_{y\in L}Q(y)^{-1}}\qquad (v_Dx\ge l_0).}
\end{equation*}
Insert this identity in the numerator integral. The translation \(-\beta y/t\) stays on the upper support,
since
\[
 l_0+4h-s-L'=2h-m+1\ge1 .
\]
The polar of \(P_t\) on this support is \(\psi_D(txy)\).
Thus completing the scalar sum leaves \(P_t(-\beta y/t)^{-1}=P_t(\beta y/t)^{-1}=\psi_F(u e_2(\beta y))\), since \(P_t\) is homogeneous quadratic. This gives \eqref{calc:118c}, with nonzero denominators by perfection. In particular these formulas compare formal sums; they do not assume a stable pure norm character at the upper height.

For an odd increment of grade \(n\), either exponent in \eqref{calc:118c} has grade at least
\(-s+n+2l_0+g=n+1-8e-(g\bmod2).\)
Thus both unit values are one for \(n\ge8e+1\). In \eqref{calc:107q} at \(n\equiv2\bmod4,\ n\ge8e+2\), the two sums for grades one and one plus the second increment agree termwise by this same bound at grade \(n-1\). The ground character is trivial above ground grade \(2e\).

For the additional phase \eqref{calc:118b} the corresponding linear arguments are
\begin{equation*}
\fitmath{.987\linewidth}{\frac{1}{\beta+t}-\frac1\beta=-\frac{t/\beta}{\beta(1+t/\beta)},
 \qquad \frac{1}{\beta+1/u}=\frac{u\beta}{\beta(1+u\beta)} .}
\end{equation*}
At grade \(n\) both have grade \(s+n\), also for a change of increment of grade \(n\). After multiplying by \(a\) and tracing the lower bound is \(s-4B_*+n>0\) for \(n\ge8e+1\). This proves the identical assertion on the odd lines and in \eqref{calc:107q} for \(\delta\). The finite cutoff of \eqref{calc:107p} and successive cancellation now give
\begin{equation}\label{calc:118d}
\fitmath{.86\linewidth}{M_\beta(\theta)|_{U_D^{8e+1}}=1 .}
\end{equation}
\proofstep{2}{Contraction of both factors and inversion}\hypertarget{proofstep:3797702}{} 

Here \(m_0\ge8e+1\). For \(l_0\le N\le8e\), let the quotient of two adapted arithmetic labels kill \(U_D^{N+1}\). Put \(D_*=s-w-N\ge l_0\). The proof of \eqref{calc:114f} applies to the formal part since for \(k\ge N-1\)
\begin{equation*}
\fitmath{.987\linewidth}{D_*+k\ge s-w-1\ge m_0,\qquad
       -s+2D_*+k+g\ge s-w-4e-N-1\ge0 .}
\end{equation*}
In the possible equality \(s=20e+1,\ w=8e,\ N=8e\), the required odd increments have grade at least \(N\), not \(N-1\): a grade \(n\equiv2\bmod4,\ n\ge N\) has \(n-1\ge N+1\). Thus every needed exponent has positive grade.

For \eqref{calc:118a} choose the same coefficient \(d_1\) for both labels. One may take \(d'_0-d_0\) of grade at least \(-w-N\), by representing the character change on the refinement lattice and restricting it to the midpoint used for \(d_0\). The extra gain relative to the lower bound for \(d_0\) is
\(G=s/2+B_*-w-N>0 .\)
In the difference of the two norms at least one factor has this gain. Hence the difference \(a'-a\) has grade at least \(-4B_*-w+G\). For every increment or change of grade \(k\ge N-1\) its traced exponent in \eqref{calc:118b} has grade at least
\(s-4B_*+N-1+G=3s/2-5w/2-6e-1>0 .\)
Thus the quotient of the two full corrections kills \(U_D^N\). If the quotient of the input labels already kills \(U_D^{l_0}\), their refinements and all scalar integrals coincide. As in \eqref{calc:112f} the finite iteration starting with the adapted compact label stays adapted, contracts to the unique arithmetic label, and inverts division by the full correction.

\proofstep{3}{Bijection and unramified quadratic tests}\hypertarget{proofstep:3799306}{}\hypertarget{proofstep:3799379}{}  We combine the three ranges of
\(w\).

For \(w\le5e\) take \(\alpha=0\) and \eqref{calc:112a}. For \(5e<w\le6e\) take the adapted value \(\alpha=\lfloor(w-4e)/2\rfloor\). Then \(w-\alpha\le5e\), so \eqref{calc:114b}--\eqref{calc:114c} apply with \(4L>4h\). Indeed \(m>2(w-\alpha)\), \(m>2W_0\), and \(m+3\alpha>2w\); in the upper case \(h>w-\alpha\). There is no fourth-order supplement and the finite-sum proof \eqref{calc:118c}--\eqref{calc:118d} and contraction apply with \(\delta=1\). For \(w>6e\) use the full construction above. The same \(\alpha\) is used at every presentation of a given \(w\).

The compact adaptation, its intrinsic precision and the required change of power basis now follow from \eqref{calc:116a}. In particular \(m+\alpha-w>4e\) in every case. An inducing character on the arithmetic side has an ordinary coefficient on \(U_D^{m_0}\), since \(2m_0\ge s+1-w\) and its Swan \(s-w\) is at least \(m_0\). For intrinsic recovery use the common subgroup \(W_F^{s/4-e}\), since with the notation of \eqref{calc:114g}
\(b\le4e<s/4-e\le(s-b_{ij})/4 .\)
The trace from grade \(a_{ij}\) reaches grade
\(\lceil s-w-b_{ij}\rceil\) in the inducing field. Indeed
\(s-w-b_{ij}-m_0=m+\alpha-w-1-b_{ij}\ge0\), since
\(m+\alpha-w\) is integral and strictly exceeds \(4e\). All higher terms are killed because \(2a_{ij}/r-(s-w)\ge s-20e>0\). Thus these four simultaneous eigenspaces intrinsically recover the inducing pair. The intertwining and fixed-coefficient arguments after \eqref{calc:114g} now apply using \eqref{calc:116a}, including both directions of independence. The odd-Swan induction theorem gives exhaustion, and ordinariness after lower scalar twist follows as after \eqref{calc:114g}: the norm term of degree four is killed on grade \(m_0\), since \(4m_0>s\). This gives consistency on scalar-twist orbits.

Finally let \(H/F\) be unramified quadratic. As in \eqref{calc:110b}, use the norm pullback of the arithmetic line on \(D'=DH\); it has the embedded formal offset. The unramified calculation \eqref{calc:110c}--\eqref{calc:110e}, being an identity for the formal Gaussian part, gives precisely the required ratio of the two formal prescriptions. For the extra character one can use the same \(d_0,d_1\)
after extension, where \(d_1=d(1)\). Indeed on grade \(J_s=\lfloor(s-w)/2\rfloor+1\), the additional phase in \eqref{calc:110b} vanishes since \(2J_s>s-w\). For the coefficient representing \(y^2/2\) on grade \(J_0=\lfloor-w/2\rfloor+1\), the extra norm of \(y\) in the trace-square identity is likewise killed since \(2J_0>-w\). Hence the ground coefficients \(A,C\) are unchanged. At an endpoint \(\beta+c,\ c\in H^\times\), the supplementary phase over \(H\) is the original ground character at \((\beta+c)(\beta+\bar c)\). To see this without any factorization assumption, take any exact presentation \(f\) of that norm over \(F\). The exponent difference is \eqref{calc:118b} applied to the two conjugate shifts minus the ground shifts, namely a trace of \(-aT_0/\beta\) for the quotient of their rational functions. The same bound \eqref{calc:107f} applies because the two extra roots have integral ground valuation, distinct from that of \(\beta\). Thus the exponent difference is killed as before. Zero shift gives the identity directly. Ground restrictions already agree; generation and \eqref{calc:110a} finish the proof, with all signs and translates.
\end{proof}

\begin{lemma}[Primitive tests from the scalar comparison]\label{calcs:D1.69}
Let \(s>16e\) be odd and suppose the quartic pair has the prescribed ordinary coefficient, inducing line, determinant, and signed scalar factors. Every matched odd quadratic core of Swan conductor \(b_0\) satisfying \(3b_0\le s\) has the comparison after all scalar translates. In particular the primitive tests are covered throughout the scalar range above \(20e\).
\end{lemma}
\begin{proof}
Write \(b_0=2t_0\) for the Swan conductor of the core.
The hypothesis \(3b_0\le s\) gives \(3t_0\le s/2\). We use only
the ordinary coefficient, inducing line, determinant and scalar
comparisons specified in the lemma.
Put \(k=\max(s/4,h)\), with \(h\) the scalar height. In the range \(2t_0\le k\) apply the restriction argument
following \eqref{calc:110f}, since \(k>4e\) exceeds the last
permutation break. In the other range one has
\(t_0>k/2>2e,\qquad 2k\ge3t_0 .\)
The compact formula is \eqref{calc:19}, including its possible equality at the lower source. For a primitive defining field, in the proof of \eqref{calc:19} over the odd-index tame field of ramification index \(r\), the two quadratic breaks are \(rw/3<2re\). Thus \(rt_0>rw/3\). The high restriction branch, the true midpoint substitution and the odd-degree descent there need only \(2k\ge3t_0,\ 2k>w\) and the ordinary data; these hold since \(w\le8e\).

For a tower \(F\subset R\subset D\) of breaks \(i,l\) as in \eqref{calc:110f}, \(i\le2e,\ l\le4e,\ w=2i+l\). The first restricted depth is \(2t_0-i\) since \(t_0>i\). If \(2t_0-i>l\), both restriction estimates in \eqref{calc:110g} apply with the same positive margin. Indeed \(4k\ge6t_0\) kills their errors and \(2(4k-w)-3(4t_0-w)>0\). The line on \(D\) is ordinary at the shifted coefficient on grade \(\lceil2k\rceil\) and has Swan \(4k-w>2k\), so the change to a genuine midpoint is harmless by the last estimate following \eqref{calc:110g}.

If \(2t_0-i\le l\), the second restriction has depth at most \(l\) by the first segment of the inverse Herbrand function, including at equality. The scalar line on \(D\) has Swan \(4k-w>8e\ge2l\). Determinant-relative stability makes the arithmetic quotient by the two scalar references one. The corresponding compact phase of \eqref{calc:19} is also one, by the trace ideal:
\begin{equation*}
\fitmath{.86\linewidth}{v_F\big(n\Tr_{D/F}(z^{-1})\big)
           \ge k-2t_0+w/4
           \ge k-i/2-3l/4
           \ge k-4e>0 .}
\end{equation*}
Thus one does not need to continue the high-break restriction formula past its domain. Restoring the two matched scalar factors proves the comparison.

For odd \(s>20e\), Proposition~\ref{calcs:D1.68} supplies the
scalar comparison. Every twist-minimal primitive core has
\(b_0\le6e-1\), hence \(3b_0\le s\). The remaining cores therefore
have ramified quadratic presentations with \(3b_0>s\). Their
translates still need to be considered even when the translated
depth is integral.
\end{proof}

\begin{lemma}[Smaller ramified quadratic cores above twenty times the ramification index]\label{calcs:D1.70}
At odd \(s>20e\), the adapted scalar construction gives the signed comparison for the smaller ramified quadratic cores, including the cases with different compact and arithmetic fields and all scalar translates. After the low-core and primitive reductions, only common-field cores with \(b\ge4j+1\) and \(3b>s\) require the joint higher-norm phase comparison.
\end{lemma}
\begin{proof}
Let \(s>20e\) be odd. For a source with \(w\le5e\) use \eqref{calc:112a}
and its arithmetic scalar prescription. For \(5e<w\le8e\) put
\begin{equation}\label{calc:120a}
\fitmath{.86\linewidth}{d=w/4,\quad \alpha=\lfloor(w-4e)/2\rfloor,\qquad
 D_0=d-\alpha/4,\quad m=(s+1)/2,\quad
 m_0=m-\alpha,\quad l_0=m+\alpha-w .}
\end{equation}
We use a matched source pair with arithmetic line \(\theta\) ordinary at
\(\beta\) on grade \(m_0\), and assume the scalar correction is the
formal Gaussian prescription times the extra character of \eqref{calc:118b}.
Only its derivative formula and the bound
\(v_D a_*\ge-4B_*-w,\ B_*=(w+4e)/2\) are needed, where
\(\delta(\beta+t)=\psi_D(-a_*/(\beta+t))\) and \(\delta|_{F^\times}=1\).
We use these hypotheses also on a lower scalar translate of the source.
Then the smaller quadratic cores and all their scalar translates
compare with their signs. The proof does not require a transport of
the compact labeling to any common inducing field.

The signed comparison for each smaller core of Swan \(3j\le b\le4j-1\) uses the true arithmetic quadratic field \(H\) and the possibly different compact quadratic field of \eqref{calc:105a}. The source hypotheses hold by Proposition~\ref{calcs:D1.68}, with the supplementary character equal to one if \(w\le6e\). Put \(k=\max(s/4,h)\) as in Lemma~\ref{calcs:D1.69}.

\proofstep{1}{The arithmetic test for \(3j\le b\le4j-1\)}\hypertarget{proofstep:3808269}{} Suppose the arithmetic test satisfies \(3j\le b\le4j-1\). 

After absorbing a lower scalar translate into the source, use
\eqref{calc:105b}--\eqref{calc:105g} with either \(k=s/4\) or \(k=h>s/4\). Write
\(t_H=b/2,\ a_H=j/2\). Then
\(t_H<4a_H\le4e,\qquad k>5e,\qquad k-t_H>e .\)
Put \(I=\min(\lceil(b-j)/2\rceil,\lceil k\rceil-j)\),
\(J=b-j+1-I\). The arithmetic test has refinement
\begin{equation*}
\fitmath{.987\linewidth}{\psi_H(cy)/\xi(1+y)=\psi_H(cy^2/2-u_H y)
                \qquad (v_H y\ge I)}
\end{equation*}
by \(3I>b-j,\ 2I\ge\lfloor(b-j)/2\rfloor+1\) in \eqref{calc:105g}.
It is trivial at the true ordinary grade \(\lfloor(b-j)/2\rfloor+1\)
and hence satisfies \eqref{calc:32} at grade \((b+1)/2\). The ratio in
\eqref{calc:105g} is exactly
\begin{equation}\label{calc:120b}
\fitmath{.86\linewidth}{R_x=G_H(c+x,u_H+u_x)/G_H(c,u_H).}
\end{equation}
Indeed the scalar offset gives the phase \(\psi_F(-x N_H y)\)
on grade \(I\) by the trace bound there. Both Gaussian phases
are trivial on grade \(J\), whose polar annihilator in either
case is grade \(I\). This includes integral scalar coefficients
with formal offsets, and the value at zero is one.

\proofstep{2}{Joint support and the possible ground fourth coefficient}\hypertarget{proofstep:3809440}{} 

Let \(z=\beta+q\) and \(E=D\otimes_F H\). For \(w\le5e\) the
proof of \eqref{calc:108d}--\eqref{calc:108e} applies since \(k>w,\ k>2j\), as after
\eqref{calc:112g}. The residual trace to \(H\) reaches grade
\(\lceil k\rceil-j\ge I\); higher increments have \(H\)-grade
\(>k>b/2\), so the preceding test refinement suffices.
We now treat \(w>5e\). The estimates apply to either kind of quartic by its restriction bound.

Let \(r\) be the ramification index of each field component and
\(a_E=d+\ell\) its normalized wild different. From \eqref{calc:108c},
\begin{equation}\label{calc:120c}
\fitmath{.86\linewidth}{0\le2\ell\le a_H\le e,\qquad
 D_0\le3e/2,\qquad
 m+3\alpha\ge2w .}
\end{equation}
For the last inequality use \(m\ge10e+1\) and
\(w+3(w\bmod2)\le8e+2\). It implies both refinement bounds
on \(l_0\). Also \(2\ell+\alpha/2<d\).
Indeed equality would require \(2\ell=a_H=e\), or relative
break \(j_D=2j\) at \(j=2e\). For a tower the sharper bound
\(j_D\le\max(j_R,2j_R-i')\), with
\(j_R\le\max(j,2j-i)<2j\) and
\(2j_R-i'\le\max(2j-i',4j-w)<2j\), excludes this.
For a primitive source use \(j_D=\max(j,4j-w)<2j\).

We use the grades
\begin{equation}\label{calc:120d}
\fitmath{.86\linewidth}{\begin{aligned}
 m_E&=\begin{cases}
  \lceil r(k/2-\ell-\alpha/4)\rceil,&q=0,\\
  \lfloor r(k/2-\ell-\alpha/4)\rfloor+1,&q\ne0,
 \end{cases}\\
 L_E&=rk+1-ra_E-m_E,\qquad X=L_E/r .
 \end{aligned}}
\end{equation}
On the ordinary group the order \(Y\ge k/2-\ell-\alpha/4\)
is strict when \(q\ne0\). Its trace to \(D\) reaches grade \(m_0\)
by rounding the odd half-integer \(s/2-\alpha\) upwards. The
other traces have order at least \(k/2+D_0-a_K\) with
\(a_F=0\). The quadratic terms over \(D,H\) have order at least
\(2Y>k-d\) and \(2Y>4e-a_H>t_H-a_H\), respectively.
For the latter use \(2\ell\le a_H,\ \alpha/2\le e\).
Over \(F\) use
\begin{equation*}
\fitmath{.987\linewidth}{e_{2,E/F}(y)=\Tr_D N_{E/D}y+
                   e_{2,D/F}(\Tr_{E/D}y).}
\end{equation*}
By \eqref{calc:114b} the gain over \(2Y\) is at least
\(\min(d,2\ell+d-e)\ge2\ell+\alpha/2\), sufficient by the
strict inequality when \(q\ne0\). Also \(Y>k/4\) and
\(3Y+a_E>k\), using \(2\ell+\alpha/2<d\) and \(k/2>\alpha/4\).
This proves ordinariness and the indicated residual grade by
the trace estimates \eqref{calc:115e}. On a split algebra use simultaneous
translations on both components; the displayed elementary
coefficient identities apply to the entire product.

For \(q=0\) one has exactly \(X=l_0/4\), since \(r=4\) or \(8\)
and \(s\) is odd. For \(q\ne0\),
\(X\ge k/2-D_0\) and \(k=h\ge5e+1\). In both cases
\(X\ge k/2-D_0,\qquad 2X\ge m_0/4,\qquad 3X+d>k .\)
For zero scalar use \eqref{calc:120c}. For the other case use
\(4d-3\alpha/2=(w+12e+3(w\bmod2))/4\le5e+1/2<k\).
Thus the traces reach the residual ideals, including grade \(I\)
on \(H\), and the quadratic terms are ordinary. Over \(H\)
use \(2X>2e\), and over \(F\) the preceding extra gain,
since \(2X+d-e>k/2\). In this last bound the gain
\(\min(d,2\ell+d-e)\) is at least \(d-e\).
The cubic terms and denominator errors vanish by \(3X+a_E>k\).
Over \(H\) the fourth term vanishes by \(4X>4e>t_H\).
Over \(F\) every term of degree at least five vanishes since
\(5X>k\). For degree four put
\(A=\Tr_{E/D}x,\ T=N_{E/D}x\). Then
\begin{equation*}
\fitmath{.987\linewidth}{e_{4,E/F}(x)=N_DA+e_{2,D/F}(T)+e_{2,D/F}(A)\Tr_D T
       -\Tr_D A\Tr_D(TA)
       +\Tr_D(TA^2).}
\end{equation*}
Apart from \(N_D A\) these terms have order \(\ge4X+d-e>k\).
For this bound use \(k\ge5e+1\) and
\(4D_0-d+e=(w+12e+2(w\bmod2))/4\le5e+1/4\).
The residual integrand consequently equals
\begin{equation}\label{calc:120e}
\fitmath{.86\linewidth}{\psi_E\!\left((z+c)x^2/2-(u_D+u_H+u_q)x\right)
                          \psi_F(-qN_D A).}
\end{equation}
The fourth term itself lies in the scalar ordinary group by
\(4X>k/2\). Its denominator errors are included in the degree-five
bound.

\proofstep{3}{The fourth term vanishes after translation along \(D\)}\hypertarget{proofstep:3813602}{} 

Assume \(q\ne0\) in the adapted case \(w>5e\). Integrate by translations by
\(y\in D\) of grade \(J_D=\lfloor2(k-d)\rfloor+1\).
These translations preserve the residual lattice, since their
normalized order \(Y_D>(k-d)/2\) exceeds \(X\) by
\(D_0-d/2\ge e/2>1/r\) and the rounding in \eqref{calc:120d}.
They replace \(A\) by \(A+2y\), leaving the last factor of \eqref{calc:120e}
unchanged since \(4X+e>k\). Their homogeneous Gaussian phase
is one, since it is \(\psi_D((z+\Tr_H(c)/2)y^2)\)
and \(k-t_H>e\). Thus both integrals, with and without the last
factor, localize on
\begin{equation*}
\fitmath{.987\linewidth}{zA+\Tr_{E/D}(cx)-2u_D-\Tr_H u_H-2u_q
                  \in\pp_D^{1-w-J_D}.}
\end{equation*}
After division by \(z\) this error has intrinsic grade at least
\(4k-4d-\lfloor2(k-d)\rfloor>k\). Every term beyond \(A\)
has normalized order \(>k/4\) after the division. For the
\(cx\) term use \(X+k-t_H>X+e>k/4\).
For the source offset use
\(v_Fu_D\ge-s/8-(d+e)/2\);
for the test and scalar use \(v_Fu_H\ge-(b+j+2e)/4\ge-3e\)
and \(v_Fu_q\ge-(k+e)/2\). These follow by the argument of
\eqref{calc:86b}, restricting the ordinary identity to a grade on which the
homogeneous square is trivial. Hence on this support
\(v_FA>k/4\). Indeed \(v_F(2u_D/z)\ge k/2-d/2+e/2>k/4\)
by \(d\le2e\), and \(v_F(\Tr_H u_H/z)\ge k-3e>k/4\).
The other scalar term has order at least \((k+e)/2\).
It follows that \(v_F(qN_D A)>0\). The joint factor is exactly the formal Gaussian with the actual
offsets.

\proofstep{4}{The source correction on the joint norm}\hypertarget{proofstep:3815080}{} 

There is no extra source phase for this argument. In \eqref{calc:118b} take
an exact scalar presentation of
\(P_*(\beta)=N_H(\beta+q+c)\), with \(P_*(X)=N_H(X+q+c)\).
The difference of its logarithmic derivative from
\(P_*'(\beta)/P_*(\beta)\), multiplied by \(\beta\), has
grade at least \(w\) by \eqref{calc:108k}. Its contribution to the
\(a_*\)-phase after trace has grade at least
\(s-4B_*+w=s-w-8e>0\). Since \(k-t_H>e\), the logarithmic
derivative
\[
 \frac{P_*'(\beta)}{P_*(\beta)}=\frac{2z+\Tr_H c}{N_H(z+c)}
\]
has order at least \(k+e\). Multiplying by \(a_*\) and tracing gives
grade at least \(4(k+e-B_*)>0\), since \(B_*\le6e\).
Thus \(\delta(P_*(\beta))=1\), as required.

We use \eqref{calc:120b} and the exact presentation
\(N_{E/H}(z+c)=(N_Dz)\ell_A(1+x_A/c)\). Its formal value is
\(\kappa(N_Dz)\kappa(\ell_A)R_{x_A}\).
Apply the formal identity following \eqref{calc:109i} to this list,
with the ground scalar factor of exponent eight. The result is precisely
\begin{equation}\label{calc:120f}
\fitmath{.86\linewidth}{\frac{\lambda_{E/F}K_E(\Phi,z+c)}{C_\chi}
          =\mu_D(z^2U_A)\kappa(N_Dz)\kappa(\ell_A)R_{x_A}.}
\end{equation}
This is \eqref{calc:105h}. The differential \eqref{calc:105j}--\eqref{calc:105l} uses only
\(k>2j\), the ordinary source law at increments of order \(>k/2\),
and the two quadratic fields. It proves the signed comparison,
including the endpoint \(b=3j\) where the two scalar heights are
\(<j\). This completes the smaller-core calculation under \eqref{calc:120a}
and its scalar hypothesis.

Taken with Lemma~\ref{calcs:D1.69}, this leaves only common-field ramified inductions \(b\ge4j+1\) with \(3b>s\) for the theorem at odd \(s>20e\). For \(w\le5e\), \eqref{calc:112a} already handles these. Thus the remaining question in this interval has \(w>5e\) and is the true joint stationary phase with its higher norm coefficients.
\end{proof}

\begin{proposition}[The full correspondence above twenty times the ramification index]\label{calcs:D1.71}
At every odd minimum Swan conductor \(s>20e\), the quartic construction and inverse preserve the determinant and every signed rank-one and rank-two local factor. No restriction on the totally ramified quartic defining field is required; the joint correction includes its higher norm coefficients.
\end{proposition}
\begin{proof}
Let \(s>20e\) be odd, \(5e<w\le8e\). For \(w>5e\) write \(A=w/4\). Let \(H/F\) be ramified quadratic of break \(j\), put \(B=j/2\), and take the common arithmetic quadratic test of odd Swan \(b\ge4j+1\). We use the coefficients \(\beta,c\), of respective intrinsic grades \(-s,-b\), at which the arithmetic lines \(\theta,\xi\) are ordinary on grades
\begin{equation}\label{calc:121a}
\fitmath{.86\linewidth}{\lfloor(s-w)/2\rfloor+1,\qquad
             \lfloor(b-j)/2\rfloor+1.}
\end{equation}
These choices are available by the fixed-coefficient inverse on the arithmetic side, including rank two as before \eqref{calc:18}. Choose the arithmetic coefficient of the source by trace
duality on its strict midpoint. The inverse on classes in
Proposition~\ref{calcs:D1.68} permits changing the compact
presentation to this coefficient before forming the joint
quotient, since that inverse uses only scalar comparisons. For \(J_s=\lfloor(s-w)/2\rfloor+1\) one has
\(J_s-l_0=\lceil w/2\rceil-\alpha=2e+(w\bmod2)\)
and \(J_s\le m_0\). The refinement is therefore one on
\(\pp_D^{J_s}\), and we can take \(d_0=0\) in
\eqref{calc:117e}. If a lower twist is first moved to the source, make this choice for the resulting arithmetic line. Take \(q=0\), or include a scalar \(\chi\) of height \(h>\max(s/4,b/2)\) with ordinary coefficient \(q\). Put
\begin{equation*}
\fitmath{.987\linewidth}{E=D\otimes_F H,\qquad d=c+q,\qquad z=\beta+d,\qquad
 t=-v_Fz=\max(s/4,b/2,h)>5e ,}
\end{equation*}
omitting \(h\) when no scalar is present. Let \(\Phi\) be the product of the three norm pullbacks, omitting the absent scalar. With \(U=u_D+u_H+u_F\) the sum of their true offsets, \(P(X)=N_D(X-\beta)\), and \(C=N_D d(1)\) of \eqref{calc:117f}, we prove
\begin{equation}\label{calc:121b}
\fitmath{.86\linewidth}{K_E(\Phi,z)
      =G_E(z,U)\,\psi_H\left(-\frac{C d^3}{P(-d)}\right).}
\end{equation}
This is exactly the supplement in the source norm argument. Indeed \eqref{calc:118b} on the polynomial \(N_H(X+d)\), by the logarithmic derivative as in \eqref{calc:107f}, gives the sum of its two partial fractions, which is the displayed trace to \(F\). Explicitly the same exact-relation proof of \eqref{calc:118b} applies to the quotient of this polynomial by any signed ground presentation with the same value at \(\beta\), because both of its linear factors have roots of valuation distinct from \(v_F\beta\). For \(5e<w\le6e\) the displayed supplementary phase is one directly, since \(v_F(Cd^3/P(-d))\ge t-2A-2e>0\); one may still use the notation \(C=N_Dd(1)\) of \eqref{calc:117f}. The test and upper scalar reference have the original normalizations.

\proofstep{1}{Stationary groups and the terms through degree four}\hypertarget{proofstep:3820464}{} 

We use normalized valuations \(v=v_F\) throughout. Put \(W=a_E=A+\ell\) for the normalized wild different of a component of \(E\). All components have the same invariants. The following bounds will be used:
\begin{equation}\label{calc:121c}
\fitmath{.86\linewidth}{0\le\ell\le B/2,\quad B\le e,\quad
   W\le9e/4,\quad A+2\ell\le 3e .}
\end{equation}
The first bound is \eqref{calc:108c} or its primitive counterpart, since \(A>B\). If \(A\le3e/2\) then \(W\le2e\). Otherwise there is a quadratic tower with breaks \(i,b'\) and \(w=2i+b'\), \(b'\le4e\). As in \eqref{calc:115a} the break over \(D\) is at most \(\max(j,2j-i)\), so \(\ell\le(4e-i)/8\le(3e-A)/4\). This gives the third bound. The last follows already from \(2\ell\le B\).

Write
\(X=(t-W-e)/2,\qquad Y=(t-W)/2 .\)
On a component of ramification index \(r\) use ordinary grade \(\lfloor r(Y+e/2)\rfloor+1\) and residual grade \(\lceil rX\rceil\). These are dual cutoffs for the joint character. We write \(S_{i,K}(x)=e_{i,E/K}(x)\) for \(K=D,H,F\) and \(a_K=A,B,0\) respectively. Products of fields use the total elementary coefficients. For \(v x\ge R\) in every component the trace and Newton identities give
\begin{equation}\label{calc:121d}
\fitmath{.86\linewidth}{\begin{aligned}
 v S_{1,K}&\ge R+W-a_K,\qquad
 v S_{2,K}\ge2R+\max(0,W-a_K-e),\\
 v S_{3,K}&\ge3R+W-a_K,\qquad
 v S_{5,K}\ge5R+W-a_K,\qquad v S_{i,K}\ge iR .
 \end{aligned}}
\end{equation}
For odd degrees use that the odd multiplier in Newton's identity is a unit, and each term contains a trace. The same estimates apply to a single component by setting the others equal to zero.

On \(v x>Y+e/2\) every trace is ordinary, and \(v S_{i,K}>t-a_K\) for \(i\ge2\), by \eqref{calc:121c}--\eqref{calc:121d}. For example the degree-two bound uses \(2Y+e=t-W+e\) and the third uses \(3(Y+e/2)+W>t\). All terms past the trace are thus killed. The last nontrivial grade \(r(t-W)\) lies in the ordinary group, so the normalized Tate integral localizes exactly on the residual lattice.

On \(v x\ge X\), the traces reach the respective true refinement groups. For \(D\) use \(X+\ell\ge(s/4-A-e)/2\), whose rounded \(D\)-grade is \(l_0\) of \eqref{calc:117b}. For \(H\) use \(X+W-B\ge b/4-B\), and for \(F\) use \(X+W>h/2\). The second coefficients already reach the ordinary groups in \eqref{calc:121a}, because
\(2X>(t-A)/2,\qquad t-B-2e>(t-B)/2,\qquad t-2e>t/2 .\)
Here the first uses \(A+2\ell+2e\le5e<t\). Higher terms also reach the ordinary groups by \eqref{calc:121d}. Degree five is killed since \(5X+W>t\), and degrees at least six since \(6X>t\). In factoring the norm at \(1+S_{1,K}\), the two errors \(S_{1,K}^2 S_{2,K}, S_{1,K} S_{3,K}\) have orders at least \(4X+2(W-a_K)>t-a_K\), and \(S_{1,K} S_{4,K}\) is also killed.

Put \(T_i=S_{i,H}\). With the signs of \eqref{calc:107b} the exact phase on this residual lattice is the formal Gaussian \(\Psi(x)=\psi_E(zx^2/2-Ux)\) times
\begin{equation}\label{calc:121e}
\fitmath{.86\linewidth}{\psi_E(-zx^3/3)\ \psi_H(-d\,N_{E/H}x)\
                        \psi_F(-q\,N_H T_2(x)).}
\end{equation}
Indeed the cubic remainder is \(b_K(S_{1,K}S_{2,K}-S_{3,K})\) for each coefficient \(b_K=\beta,c,q\). By Newton this is \(b_K(S_{1,K}^3-\Tr_{E/K}(x^3))/3\). The trace-cube term is killed since \(3X+3(W-a_K)>t-a_K\), using \(t>A+3e\) in the worst case. The quartic term over \(D\) is absent. Over \(F\) it is computed from
\begin{equation*}
\fitmath{.987\linewidth}{S_{4,F}=\Tr_{H/F} T_4+
             \Tr_{H/F}(T_1\bar T_3)+N_H T_2 .}
\end{equation*}
The middle term is killed by \eqref{calc:121d}. These calculations retain all norm rows.

\proofstep{2}{The critical coset}\hypertarget{proofstep:3824192}{} 

On the group \(v y>Y\) the formal Gaussian is additive. Write its value there as \(\psi_E(-L y)\) for a trace-dual representative \(L\). The polar is the raw pairing times \(z\), so its integral is supported after translation on
\begin{equation}\label{calc:121f}
\fitmath{.86\linewidth}{x_*+\{v x\ge Y\},\qquad x_*=L/z .}
\end{equation}
Here and in what follows a valuation cutoff means the corresponding rounded grade on each component. We may take \(v L\ge X-t\), since \(\Psi\) is trivial on the ordinary group. Every factor in \eqref{calc:121e} is constant on each coset of this size inside the residual lattice. For the cubic this follows from \(2X+Y+W>t\). For the quartic over \(H\), put
\begin{equation}\label{calc:121g}
\fitmath{.86\linewidth}{D_*=W-B-e,\qquad K_*=2W+2e-B-t<\min(e,2D_*) .}
\end{equation}
The strict bounds are \(2\ell\le B,\ A\le2e,\ t>5e\), and \(B\le e\). If \(K_*<0\) the phase is already one. Otherwise \(D_*>0\), hence \(W-B>e\). In varying \(x\) by \(y\) of order \(\ge Y=X+e/2\), the four terms of \(N_{E/H}(x+y)-N_{E/H}x\) have orders at least \(4X+i e/2\), with an extra \(W-B\) at \(i=1,3\), by \eqref{calc:121d} applied to \(y/x\). This use of a field is legitimate here. Indeed \(K_*\ge0\) implies \(A>3e/2\). If \(E/D\) were split or unramified, \(j=i\) in the tower of \eqref{calc:121c}, since the first restriction at unequal breaks has positive break strictly below \(b'\). Then \(W=A\le B+e\), a contradiction. Thus \(E/H\) is totally ramified quartic. The zero argument follows directly. The stated gains exceed \(K_*\), proving constancy. Finally \(vT_2\ge t-B-2e\) and \(v\Delta T_2\ge t-B-e\), by the degree-two trace polar and \eqref{calc:121d}. Therefore the difference of its quadratic norms has order at least \(\min(2t-B-3e,2t-2B-2e)>t\). This proves the remaining constancy and localizes both integrals on \eqref{calc:121f}. It remains to evaluate \eqref{calc:121e} there.

\proofstep{3}{Gaussian cancellation of the scalar norm}\hypertarget{proofstep:3826152}{} 

In fact \(vT_2(x_*)>t/2\). We give the argument because the crude degree-two bound need not suffice. For every \(\delta\in H\) of order \(\ge-t/2-B\), the factor \(\psi_E(\delta x^2/2)\) is constant on \eqref{calc:121f}. Indeed \(2Y+W+v\delta-e>0\) and \(X+Y+W+v\delta>0\). Both the original and perturbed full Gaussians localize on this same coset, since the restriction to the translating group is unchanged and multiplication of the centre by \(z/(z+\delta)\) changes it by order \(\ge Y\). Thus
\begin{equation}\label{calc:121h}
\fitmath{.86\linewidth}{\psi_E(\delta x_*^2/2)
   =\frac{\gamma_E(z+\delta)}{\gamma_E(z)}
      \psi_E\!\left(\frac{\delta U^2}{2z(z+\delta)}\right).}
\end{equation}
Here \(\gamma_E(a)\) denotes the index of the raw half-trace quadratic form, with products on components. Each offset \(u_K\) has valuation at least \(-(t+a_K+e)/2\), since the half-square phase is trivial on \(v y>(t-a_K+e)/2\) and the input is ordinary there. Consequently \(U^2\) is a sum of products from \(D,H\), each of order \(\ge -t-A-e\). Throughout this calculation expand the inverse joint coefficients geometrically with respect to their unique dominant summand. Each monomial is a product from \(D,H\) of order at least that of the inverse being expanded. On such products the trace to \(H\) gains \(A\), by the trace on \(D/F\). Thus the second factor in \eqref{calc:121h} is one, since its exponent after this trace has order at least \(t/2-B-2e>-B\).

For the first factor set \(u=1+\delta/z\), with \(v(u-1)\ge t/2-B>3e/2\). The norm \(N_{E/H}u\) is a square. Its linear increment has order at least \(t/2-B+A>2e\) by the same geometric expansion, and its other terms have order \(>3e\). By the Weil index multiplication law and Steinberg,
\begin{equation*}
\fitmath{.987\linewidth}{\frac{\gamma_E(z+\delta)}{\gamma_E(z)}
  =\frac{\gamma_E(u)}{\gamma_E(1)}(u,z)_E
  =\frac{\gamma_E(u)}{\gamma_E(1)} ,}
\end{equation*}
because \((u,z)_E=(u,-\delta)_E=(N_{E/H}u,-\delta)_H=1\) for \(\delta\ne0\).

Let \(d_E(1)\) represent \(\psi_E(-y^2/2)=\psi_E(d_E(1)y)\) on \(v y>-W/2\). Then \(v d_E(1)\ge-(W+e)/2\). Translation by this group in the two pure Gaussians at \(1,u\) gives
\begin{equation*}
\fitmath{.987\linewidth}{\gamma_E(u)/\gamma_E(1)
                  =\psi_E((u-1)d_E(1)^2/2).}
\end{equation*}
The two centres agree modulo order \(-W/2\) and the perturbing phase is constant on that coset because \(v(u-1)>e\). We may replace \(d_E(1)\) here by the embedded \(d(1)\) of \eqref{calc:117f}. Indeed
\begin{equation}\label{calc:121i}
\fitmath{.86\linewidth}{v(d_E(1)-d(1))\ge -A/2-\ell .}
\end{equation}
On \(v y>-W/2\) the trace to \(D\) reaches \(v>-A/2\); the difference of the two half-square phases is the phase of \(N_{E/D}y\) over \(D\), trivial on \(v y>-A/2\). Duality proves \eqref{calc:121i}. Thus the square changes by order at least \(-W-\ell\), and the substitution error is killed since \(t/2-B-e-\ell>0\). The remaining exponent has trace to \(H\) of order at least \(t/2-B-2e>-B\), by the same geometric expansion and \(v d(1)\ge-(A+e)/2\). This proves \eqref{calc:121h} is one.

The trace-square term \(\psi_H(\delta T_1(x_*)^2/2)\) is also one, since \(2(X+W-B)-t/2-e=t/2+W-2B-2e>0\) when \(W>3e/2\). If \(W\le3e/2\), the crude \(2X=t-W-e>t/2\) already proves the desired assertion. By \(2T_2=T_1^2-\Tr_{E/H}(x^2)\) we have
\(\psi_H(\delta T_2(x_*))=1\) for all such \(\delta\).
Their \(H\)-grades run from \(-\lfloor t\rfloor-j\)
upwards. The raw conductor \(\pp_H^{1-j}\) therefore gives
\(v_H T_2(x_*)\ge1+\lfloor t\rfloor\), strictly above \(t\).
This kills the last term of \eqref{calc:121e}.

\proofstep{4}{Centre precision for the fourth power}\hypertarget{proofstep:3829730}{} 

The cubic in \eqref{calc:121e} is already one if \(W\le2e\), since \(3X+W>t\). The quartic over \(H\) and the proposed term in \eqref{calc:121b} are both one if \(K_*<0\), by \eqref{calc:121g} and \(v C\ge-2A-2e\). Thus assume \(W>2e\) or \(K_*\ge0\). In both cases \(D_*>0\), \(E/H\) is totally ramified of degree four, and \(W-B=e+D_*\). For \(W>2e\) this uses \(\ell>0\), and the other case was verified following \eqref{calc:121g}.

Put \(R_*=-(t+W+e)/2=X-t\). We claim there is \(r_d\in E\) with
\begin{equation}\label{calc:121j}
\fitmath{.86\linewidth}{\begin{aligned}
 v(r_d^2-d)&\ge v d+D_*,\\
 v(N_{E/H}r_d-d^2)&\ge2v d+\min(2D_*,e),\\
 v(L-d(1)r_d)&\ge R_*+\min(D_*/2,(e-\ell)/2).
 \end{aligned}}
\end{equation}
Take a uniformizer \(\pi\) of \(E\), set \(\pi_H=-N_{E/H}\pi\), and use the Teichm\"uller expansion \(d=\sum_i[d_i]\pi_H^i\). Define \(r_d=\sum_i[\sqrt{d_i}]\pi^{2i}\). Here \(D_*\le e\) because \(W-B\le A\le2e\). The characteristic equation and \eqref{calc:121d} give \(v(\pi^4/\pi_H-1)\ge D_*\), so the first claim follows, for negative powers too.

For the second claim, the norm of a sum of the displayed monomials equals the sum of their individual norms modulo order \(2v d+\min(2D_*,e)\). For precision, the mixed coefficients of degree \(1,3\) in adding two terms have gain \(W-B>e\) by \eqref{calc:121d}. The coefficient of degree two in adding a monomial to a sum has gain \(\min(2D_*,e)\). To see this, divide by the monomial, so the other argument is a sum of squares of elements of \(E\) because the residues are perfect and all powers are even. We use
\(e_2(y^2)=e_2(y)^2-2e_1(y)e_3(y)+2e_4(y)\)
and the polar \(e_1(y)e_1(y')-\Tr(yy')\), which gains \(W-B\). All terms are estimated at the minimum order of the summands, so cancellation in a partial sum causes no loss. Each individual norm equals \([d_i]^2\pi_H^{2i}\), and the doubled cross terms of \(d^2\) have gain \(e\). This proves the second bound by finite truncation and passage to the limit.

For the last claim evaluate \(\Psi(y)\) on \(v y>Y\). All the trace increments are already in the true ordinary groups \eqref{calc:121a}, so the only terms are
\begin{equation*}
\fitmath{.987\linewidth}{\psi_D(-\beta N_{E/D}y)\,
          \psi_H(-c e_{2,E/H}(y))\,
          \psi_F(-q e_{2,E/F}(y)).}
\end{equation*}
The first factor is trivial on \(v y>Y+\ell/2\). The other two together are \(\psi_E(d y^2/2)\) times the trace-square terms with negative sign. The ground trace square is killed since \(W>e\). The \(H\)-trace square is killed since \(D_*>0\). Now compare the remaining phase with \(\psi_E(r_d^2 y^2/2)\). By the first bound of \eqref{calc:121j} the difference is trivial on
\(v y>Y+(e-D_*)/2 .\)
Since \(v(r_d y)>-W/2\) throughout \(v y>Y\), the comparison phase is \(\psi_E(-r_d d_E(1)y)\). On the common group \(v y>Y+\max(\ell,e-D_*)/2\)
the two linear characters thus agree. Its annihilator gives
\[
 v(L-r_d d_E(1))\ge -W-Y-\max(\ell,e-D_*)/2
   =R_*+\min((e-\ell)/2,D_*/2).
\]
By \eqref{calc:121i} the substitution of \(d(1)\) costs
at worst \(-t/2-A/2-\ell=R_*+(e-\ell)/2\).
This proves the last bound of \eqref{calc:121j}.

Applying \eqref{calc:121d} to the mixed terms of the norm in the last bound of \eqref{calc:121j} gives
\begin{equation}\label{calc:121k}
\fitmath{.86\linewidth}{v\big(N_{E/H}L-Cd^2\big)>4R_*+K_*
                     \qquad(K_*\ge0).}
\end{equation}
Indeed set \(h_*=\min(D_*/2,(e-\ell)/2)\). Orders relative to \(4R_*\) are at least \(W-B\) in degrees one and three, \(2h_*+D_*\) in degree two, and \(4h_*\) in degree four. The first exceeds \(e\); the second is \(\min(2D_*,A-B)>K_*\) since \(t>A+2\ell+2e\); and the last is \(\min(2D_*,2e-2\ell)>K_*\). The second line of \eqref{calc:121j} makes the remaining substitution with the required precision. Thus
\(\psi_H(-dN_{E/H}x_*)=\psi_H(-Cd^3/P(-d))\)
since \(vP(-d)=-4t\), \(v d\ge-t\), and \(4R_*+3t+K_*=-B\).

Finally let \(W>2e\), the only case in which the cubic still requires a check. Put \(h_3=(W-2e)/2>0\). We have \(h_3\le\ell/2\), \(h_3\le D_*/2\), and \(h_3\le(e-\ell)/2\). The element \(r_d\) above is congruent to an element of \(D\) to relative order at least \(\ell\): replace \(\pi^2\) by \(-N_{E/D}\pi\), using the relative trace gain \(\ell\) and the common residue field. Thus \(d\) can be replaced by an element of \(D\) with error of order \(\ge-t+h_3\), by \eqref{calc:121j}. The element \(L\) likewise agrees with an element of \(D\) up to order \(R_*+h_3\). Consequently \(z x_*^3=L^3/z^2\) agrees modulo order \(3X-t+h_3\) with an element of \(D\) of order at least \(3X-t\). The error is killed by the raw \(E\)-character since
\(3X-t+h_3+W=(t-5e)/2>0.\)
The element in \(D\) is also killed, since its trace to \(D\) is multiplication by two and \(e-\ell\ge h_3\). Division by three preserves all these bounds. This removes the cubic in \eqref{calc:121e}.

All remaining factors are the formal Gaussian and the displayed norm correction in \eqref{calc:121b}. The underlying integral and its Gaussian use the same residual and critical cosets. Measure normalizations are positive and both normalized factors have modulus one. The separate rank-two scalar reference when \(q\ne0\) is still the ordinary calculation after \eqref{calc:115f}, since \(h>b/2>2j\). This finishes the joint calculation.

\proofstep{5}{Signed tests at odd minimum Swan above \(20e\)}\hypertarget{proofstep:3835024}{} 

Insert \eqref{calc:121b} in \eqref{calc:108b}. The very same supplementary factor occurs in the source correction at \(N_{E/D}z\), by the derivative argument after \eqref{calc:121b}. It cancels before the formal Gaussian comparison. The test has its ordinary scalar comparison by \(b\ge4j+1\), and \eqref{calc:108f}--\eqref{calc:109i} give the sign \(+1\) on the remaining list, including the upper ground exponent eight. The exact presentations and all independent scalar offsets there are unchanged. Thus \eqref{calc:121b} proves the full common-field test, also on the scalar-twist orbit. For a scalar between the test and the source move it to the latter and choose its arithmetic coefficient afresh by Proposition~\ref{calcs:D1.68}; a lower scalar on the test is absorbed as in \eqref{calc:108a}.

Proposition~\ref{calcs:D1.68} supplies the two-sided construction,
all scalar tests and unramified quadratic inductions.
Lemma~\ref{calcs:D1.69} covers the primitive and lower ranges.
For smaller ramified cores with two different quadratic fields,
apply \eqref{calc:120a}. For the remaining common-field tests use
\eqref{calc:112a} when \(w\le5e\) and the preceding argument when
\(w>5e\). Unequal slopes and scalar twisting give the full local
factors as in the proof of Proposition~\ref{calcs:D1.64}.
\end{proof}

\chapter{Strict and equal increments}\label{ch:increments}

We distinguish the cases in which the two increments in the
quadratic approximation are unequal or equal. The scalar phase
determines the correction to the ordinary character. To recover
the parameter we also need to know how this correction changes
the relative trace. We compute the change in each case and use it
to obtain the two midpoint formulas.

\section{Scalar phases and the inverse construction}\label{app:D2}\runningguide{Part \thepart\quad\S\thesection\qquad Scalar phases and the inverse construction}

We first construct the maps for a strict quadratic block and for a
quartic character with equal increments. The estimates in
\S\S\ref{app:D5}--\ref{sec:end-D5} give the precision needed to
apply the comparison at the enlarged scale. In proving inversion
we also account for changes of ordinary presentation.

\subsection{Scalar correction and transport of coefficients}

\begin{proposition}[Scalar correction at the true arithmetic midpoint]\label{calcs:D2.1}
For a totally ramified quartic with \(4e<w\le8e\) and odd \(s>16e\), the scalar correction at the true arithmetic midpoint is the formal Gaussian correction with its cubic and quartic supplementary phases. Their compatible product defines the actual scalar prescription and satisfies the unramified quadratic norm law.
\end{proposition}
\begin{proof}
Let \(D/F\) be a totally ramified quartic, \(4e<w\le8e\), \(s>16e\)
odd, \(v_D\beta=-s\) and \(P(X)=N_D(X-\beta)\). Write
\begin{equation}\label{calc:122a}
\fitmath{.86\linewidth}{g=w-4e,\quad \alpha=\lfloor g/2\rfloor,\quad
 H_0=\lfloor w/2\rfloor+2e=4e+\alpha,\quad
 J_b=\lfloor(b-w)/2\rfloor+1,\quad L'_b=\lceil(b-w)/2\rceil .}
\end{equation}
Require the arithmetic character \(\theta\) to be ordinary at
\(\beta\) on \(U_D^{J_s}\). This is the full arithmetic midpoint.
The result below compares the scalar endpoints at this
coefficient and specifies the domain of the resulting inverse on
field labels.

\proofstep{1}{The residual polynomial}\hypertarget{proofstep:3838260}{} 

For \(t\in F^\times\), \(h=-v_F t\), \(N=\max(s,4h)\), take
ordinary and residual grades
\begin{equation}\label{calc:122b}
\fitmath{.86\linewidth}{I_N=J_N+2e,\qquad L_N=L'_N-2e,\qquad I_N+L_N=N+1-w .}
\end{equation}
We use \(N=s\) also at \(t=0\). In the following estimates write
\(L=L_N\), \(L'=L'_N\), \(n=N-w>8e\). Then
\(2L\ge J_N,\qquad 4L+w>N,\qquad 2L+L'+w>N.\)
These follow by inserting \(L'=\lceil n/2\rceil\) and \(L=L'-2e\).
We use \eqref{calc:117a} throughout. The arithmetic refinement on \(L_s\) is now
\begin{equation}\label{calc:122c}
\fitmath{.86\linewidth}{Q_\theta(x)=\psi_D(\beta x)/\theta(1+x)
      =\psi_D\big(\beta x^2/2-\beta x^3/3-u_Dx\big).}
\end{equation}
In fact the polar is \(\psi_D(\beta xy/(1+x+y))\) by
\(2L_s\ge J_s\). The terms after \(xy-x^2y-xy^2\) have trivial
phase by \(4L_s+w>s\). Division by the displayed quadratic and cubic
phase therefore gives an additive character, represented by \(-u_D\).
The purely quadratic refinement
\(Q(x)=\psi_D(\beta x^2/2-u_Dx)\) is one on grade \(J_s\) because
\(3J_s+w>s\). In particular \(u_D\) is an allowed formal offset of
\eqref{calc:32}.

For the scalar norm pullback on grade \(I_N\) the estimates
\(I_N+w>2h,\ 2I_N+g>N,\ 3I_N+w>N,\ 4I_N>N\)
give the ordinary coefficient \(t\). On the residual group the four
terms of the norm increment have \(D\)-grades at least
\begin{equation*}
\fitmath{.987\linewidth}{L+w>N/2,\quad 2L+g\ge N-8e>N/2,\quad
 3L+w>N/2,\quad 4L\ge2N-2w-8e>N/2 .}
\end{equation*}
Here \(w>4e\) is used in the first strict inequality. The whole
increment is thus in the scalar ordinary group. By the third Newton
identity,
\(t e_3(x)\equiv \Tr_D(t x^3/3)\pmod{\pp_F},\)
since the error before multiplication by \(t\) has grade at least
\(3L+w+g\ge3N/2+w/2-10e>N\). The trace square in \(t e_2(x)\)
is accounted for by the scalar offset \(u_t\), as in \eqref{calc:117d}.
Consequently the residual integrand is precisely
\begin{equation}\label{calc:122d}
\fitmath{.86\linewidth}{\Psi_t(x)\,\psi_D\big(-(\beta+t)x^3/3\big)\psi_F(-t N_Dx),
 \qquad
 \Psi_t(x)=\psi_D\big((\beta+t)x^2/2-(u_D+u_t)x\big).}
\end{equation}
The assertions at nonpositive heights use the same formal offsets
as \eqref{calc:107c}, with trivial scalar phase. At zero set \(u_t=0\).
Both the full integrand and \(\Psi_t\) are one on \(I_N\), and the
ordinary Tate calculation and the formal Gaussian localize on
\(L_N\) with identical normalization.

\proofstep{2}{Coset selected by the Gaussian polar}\hypertarget{proofstep:3840742}{} 

We use \(d(t)\) from \eqref{calc:117f}, with \(d(0)=0\). Thus
\begin{equation*}
\fitmath{.987\linewidth}{\psi_D(d(t)y)=\psi_F(t e_2(y))=\psi_D(-ty^2/2)
       \quad(v_Dy\ge J_{4h}),\qquad v_Dd(t)\ge-2h-H_0 .}
\end{equation*}
The restriction of \(\Psi_t\) to \(J_N\) is \(\psi_D(-d(t)y)\).
Its polar selects precisely
\begin{equation}\label{calc:122e}
\fitmath{.86\linewidth}{x_t+\pp_D^{L'},\qquad
                   x_t=d(t)/(\beta+t) .}
\end{equation}
Indeed \(v_D x_t\ge N-2h-H_0\ge L\) by \eqref{calc:122a}--\eqref{calc:122b}.
The cubic phase in \eqref{calc:122d} is constant on each coset of grade \(L'\)
inside \(L\) by \(2L+L'+w>N\). The four terms in a norm difference
as in \eqref{calc:117g} have lower bounds
\begin{equation*}
\fitmath{.987\linewidth}{3L+L'+w,\quad 2L+2L'+g,\quad L+3L'+w,\quad 4L'.}
\end{equation*}
The first and third exceed \(N\) by \(2L+L'+w>N\), the second is
at least \(2N-w-8e>N\), and the last is at least \(2N-2w>N\).
Thus translation by \(J_N\) gives \eqref{calc:122e} for the full integrand too.
In the notation of \eqref{calc:107c}, the normalized factor at \(\beta+t\)
is
\begin{equation}\label{calc:122f}
\fitmath{.86\linewidth}{G_D(\beta+t,u_D+u_t)
   \ \psi_D\!\left(-\frac{d(t)^3}{3(\beta+t)^2}\right)
   \ \psi_F\!\left(-\frac{t N_Dd(t)}{P(-t)}\right).}
\end{equation}
The upper denominator is \(G_F(t,u_t)^4\) as before. At zero both
supplements in \eqref{calc:122f} are one.

\proofstep{3}{The norm of a square-root approximation}\hypertarget{proofstep:3842208}{} 

Choose \(a=\kappa\beta^\epsilon\) a uniformizer of \(D\), with
\(\kappa\in F^\times,\ \epsilon=\pm1\), and put
\(\pi=-N_Da\). Write the Eisenstein equation as
\(p_a(X)=X^4+p_3X^3+p_2X^2+p_1X-\pi\). By \eqref{calc:117a},
\begin{equation*}
\fitmath{.987\linewidth}{a^4/\pi\in U_D^g,\qquad
 v_Dp_3\ge1+w,\quad v_Dp_2\ge2+g,\quad v_Dp_1\ge3+w.}
\end{equation*}
Write \(t=\sum_{i\ge-h}[t_i]\pi^i\) in Teichm\"uller digits and define
\begin{equation*}
\fitmath{.987\linewidth}{A=\sum_j [\sqrt{t_{2j}}]\pi^j,\qquad
 B=\sum_j [\sqrt{t_{2j+1}}]\pi^j,\qquad r_t=A+B a^2,}
\end{equation*}
with missing digits zero. Then
\begin{equation*}
\fitmath{.987\linewidth}{v_FA\ge-h/2,\quad v_FB\ge(-h-1)/2,\quad
 A^2+\pi B^2\equiv t\bmod t\pp_F^e,\quad
 r_t^2/t\in U_D^g,\quad v_Dr_t=-2h.}
\end{equation*}
The last two assertions use \(g\le4e\). We claim also
\begin{equation}\label{calc:122g}
\fitmath{.86\linewidth}{N_Dr_t/t^2\in1+\pp_F^\alpha .}
\end{equation}
For \(\alpha=0\) only integrality of the difference is meant.
Multiplying \(p_a(z)p_a(-z)\) at \(z^2=-A/B\), or using polynomial
continuity if \(B=0\), gives the exact identity
\(N_D(A+Ba^2)=(A^2-p_2AB-\pi B^2)^2+AB(p_1B-p_3A)^2.\)
The first inner expression divided by \(t\) differs from one by
order at least \(g/4\), since \(v_F(p_2AB/t)\ge g/4\) and
\(v_F(2\pi B^2/t)\ge e\). Its square therefore differs from one
by order at least \(\min(e+g/4,g/2)\ge\alpha\). The last summand
divided by \(t^2\) has order at least \(w/2\), using
\(v_F(AB/t)\ge-1/2\) and
\(v_F(p_1B-p_3A)\ge-h/2+(1+w)/4\). This proves \eqref{calc:122g}.

Fix \(d_1=d(1)\). On grade \(J_{4h}=J_0+2h\), the difference
\(d(t)-r_t d_1\) represents
\(\psi_D(-(t-r_t^2)y^2/2)\) by \eqref{calc:117f}.
At grade \(J_{4h}+2e-\alpha\) the exponent has grade, after
adding \(w\), at least \(2J_0+w+g-2\alpha>0\).
Taking the annihilator gives
\(v_D(d(t)-r_t d_1)\ge-2h-H_0+\alpha\).
For \(v_Dx\ge r,\ v_Dy\ge r+\alpha\) we have
\(N_D(x+y)\equiv N_Dx\bmod\pp_F^{r+\alpha}\),
since the four increments in \(D\)-grades after subtracting \(4r\)
are at least \(\alpha+w,2\alpha+g,3\alpha+w,4\alpha\), all at
least \(4\alpha\). Therefore, with \(C=N_Dd_1\),
\begin{equation*}
\fitmath{.987\linewidth}{\begin{aligned}
 N_Dd(t)&\equiv C t^2\bmod\pp_F^{-2h-H_0+\alpha},\\
 d(t)^3&\equiv d_1^3\,t r_t\bmod\pp_D^{-6h-3H_0+\alpha}.
 \end{aligned}}
\end{equation*}
Their precisions suffice since
\begin{equation*}
\fitmath{.987\linewidth}{N-3h-H_0+\alpha=N-3h-4e>0,\qquad
 2N-6h-3H_0+\alpha+w\ge N/2-8e>0 .}
\end{equation*}
Thus the supplementary factor in \eqref{calc:122f} is exactly
\begin{equation}\label{calc:122h}
\fitmath{.86\linewidth}{{\ \delta(t)=
    \psi_F\!\left(-\frac{Ct^3}{P(-t)}\right)
    \psi_D\!\left(-\frac{d_1^3\,t r_t}{3(\beta+t)^2}\right) .\ }}
\end{equation}
It is independent of the arithmetic label and of the scalar offset.

\proofstep{4}{The cubic factor and exact relations}\hypertarget{proofstep:3844977}{} 

Let \(f(X)=b\prod_i(X+t_i)^{m_i}\), with \(b\in F^\times\),
\(m_i\in\mathbf Z\). For \(f(\beta)\in U_D^k,\ k\ge1\), put
\begin{equation*}
\fitmath{.987\linewidth}{T=\frac{\beta f'(\beta)}{f(\beta)}
       =\sum_i m_i\frac{\beta}{\beta+t_i}.}
\end{equation*}
Then \(v_DT\ge\min(k,w)\). Indeed, represent \(f(\beta)-1\) by a
polynomial \(B(\beta)\) of degree at most three. Since the four
powers of \(\beta\) have distinct grades modulo four, every term has
grade at least \(k\). In \(f-1-B=P U\) apply the Gauss bound of
\eqref{calc:107f} on the circle of \(\beta\). This gives
\(v_D(\beta P'(\beta)U(\beta))\ge w\), while the derivative term
\(\beta B'(\beta)\) has grade at least \(k\). For an exact relation
one may take \(k\) arbitrarily large.

Set \(r_0=0\) here for the square-root approximation at zero and write
\begin{equation*}
\fitmath{.987\linewidth}{S=\sum_i m_i\frac{t_i r_{t_i}}{(\beta+t_i)^2}.}
\end{equation*}
Each summand has grade at least \(2N_i-6h_i\ge s/2\) if nonzero.
Thus
\begin{equation}\label{calc:122i}
\fitmath{.86\linewidth}{\beta S^2\equiv
        \sum_i m_i\frac{\beta t_i^3}{(\beta+t_i)^4}
                          \pmod{\pp_D^g}.}
\end{equation}
Indeed \(m_i^2-m_i\) and the doubled cross terms gain \(4e\), and
\(r_{t_i}^2/t_i\in U_D^g\).

There is \(b_4\in F^\times\) with \(\beta^4/b_4\in U_D^g\), since
\(a=\kappa\beta^\epsilon\) and \(a^4/\pi\in U_D^g\). For every \(i\)
we have
\((\beta+t_i)^4/(b_4+t_i^4)\in U_D^g .\)
The mixed terms have coefficients divisible by two and the valuations
of \(\beta,t_i\) are distinct. Expand
\begin{equation*}
\fitmath{.987\linewidth}{T=\sum_i m_i\,
   \frac{\beta^4+3\beta^3t_i+3\beta^2t_i^2+\beta t_i^3}
        {(\beta+t_i)^4}.}
\end{equation*}
Each individual monomial divided by its denominator is integral.
Consequently all the denominators may be replaced modulo
\(\pp_D^g\) by \(b_4+t_i^4\). The four resulting sums lie in
the distinct valuation classes \(F\beta^j,\ 1\le j\le4\). If \(k\ge g\)
then \(v_DT\ge g\), so each of the four sums has grade at least \(g\).
In particular the right side of \eqref{calc:122i} is zero at this precision. We get
\begin{equation}\label{calc:122j}
\fitmath{.86\linewidth}{v_D S\ge (s+g)/2,\qquad
    v_D(d_1^3 S)+w\ge(s+g)/2-3H_0+w>0 .}
\end{equation}
The last inequality follows from \(H_0\le(w+4e)/2\) and \(s>16e\).
This proves all exact relations for the cubic character, including
triviality on the entire group \(U_D^g\), with trivial ground value.

For the norm factor in \eqref{calc:122h} use
\[
 \Tr_D\!\left(\frac{\beta^3}{(\beta+t)P'(\beta)}\right)
     = \frac{t^3}{P(-t)} .
\]
Indeed, the polynomial quotient of \(X^3\) by \(X+t\)
has degree two and contributes zero. The remainder \(-t^3\)
multiplies \(-1/P(-t)\) by partial fractions.
Thus the combined exponent in \(\psi_D\) is \(-C\beta^2 T/P'(\beta)\).
After tracing it has \(D\)-grade at least
\(s-4H_0+\min(k,w)\). This is positive for \(k\ge8e+1\), since
\(s-4H_0+w\ge s-w-8e>0\). The norm factor thus also respects every
exact relation, is trivial on the ground field and kills
\(U_D^{8e+1}\).

The formal Gaussian list has \eqref{calc:107e}--\eqref{calc:107o} by the formal-offset
argument following \eqref{calc:114c}. The source offset belongs to the original
midpoint by \eqref{calc:122c}, and the estimate for changes on that full midpoint
still holds, namely \(m+\max(0,4h-s)>2h\). The unit formulas \eqref{calc:118c}
apply with the quadratic \(Q\) of \eqref{calc:122c} and grades \(L_s,I_s\).
For clarity the lower Gaussian localizes by translation at \(I_s\).
For the upper formula both Gaussian sums localize by translation
at \(I_N\), and the Fourier translation by \(\beta y/t\) stays on
\(L_N\) since \(L_s+4h-s\ge L_N\). The scalar trace-square identities
hold there by \eqref{calc:122d}. Thus the proof of \eqref{calc:118c} is unchanged. Either
formal unit exponent at odd grade \(k\) has lower bound
\(-s+k+2L_s+g\ge k-8e\). This bound applies to the change at grade
\(k\) in the formulas for both odd lines. The proof of \eqref{calc:118d} with
\eqref{calc:107p}--\eqref{calc:107q} now gives the same cutoff \(8e+1\).

Together these calculations prove that the actual prescription
\eqref{calc:107c}, multiplied at \(\beta+t\) by \eqref{calc:122h}, defines a character
\(M_\beta(\theta)\) of \(D^\times\), with
\begin{equation}\label{calc:122k}
\fitmath{.86\linewidth}{M_\beta(\theta)|_{F^\times}=\Delta_D,\qquad
                 M_\beta(\theta)|_{U_D^{8e+1}}=1 .}
\end{equation}
\proofstep{5}{Fixed-coefficient inversion}\hypertarget{proofstep:3849322}{} 

We specify the compact restrictions resulting from this calculation.
For two arithmetic labels ordinary at \(\beta\) on \(J_s\), let their
quotient kill \(U_D^{R+1}\), with \(L_s\le R\le J_s-1\).
Put \(A=s-w-R\ge L'_s\). Their refinements are
\(Q(x)\) and \(Q'(x)=Q(x)\psi_D(\beta a x)\) for some \(v_Da\ge A\),
by \(2L_s\ge J_s\) and the trace annihilator. Neither supplementary
factor changes.

Use the same translation on the two lines of \eqref{calc:118c}.
Take \(B=1\) or \(\beta\), put \(z_c=cB^2/\beta\) for \(c\in F\)
with \(v_Dz_c\ge1\), and write
\[
 \Phi_c(x)=Q(x)\psi_F(-c\,e_2(Bx)),\quad
 S_c(Q)=\sum_{x\in\pp_D^{L_s}/\pp_D^{I_s}}\Phi_c(x).
\]
The formal value on \(1+z_c\) is \(S_c(Q)/S_0(Q)\) for \(B=1\)
and its complex conjugate for \(B=\beta\). The polar coefficient
is \(\beta(1+z_c)\), since the trace product has grade at least
\(1-s+2L_s+2w>0\). Hence translation gives
\[
 \frac{S_c(Q')}{S_c(Q)}=\Phi_c(Y_c)^{-1},
 \qquad Y_c=\frac{a}{1+z_c}.
\]
For \(k=v_D(z_{c'}-z_c)\) we have \(v_D(Y_{c'}-Y_c)\ge A+k\).
Thus the two ratios coincide whenever
\[
 A+k\ge J_s,\qquad -s+2A+k+g>0 .
\]
Indeed \(Q(Y_{c'})=Q(Y_c)\) by \(Q|_{J_s}=1\) and \(A\ge L'_s\).
In the scalar exponent take first the change \(c'-c\) at \(Y_{c'}\),
then change \(Y_c\) at fixed \(c\). The first term has grade at
least \(-s+2A+k+g\). The pure quadratic and polar terms of the
second change have grades at least
\(1-s+2A+2k+g\) and \(1-s+2A+k+w\), respectively.

Every odd increment of grade at least \(R\) compares with \(c=0\).
At \(n\equiv2\bmod4,\ n\ge R\), use \eqref{calc:107q} with first
grade one. Both the second unit compared with one and the third
compared with the first use \(k=n-1\). In all cases
\[
 A+k\ge s-w-1\ge J_s,\qquad
 -s+2A+k+g\ge s-w-4e-R-1\ge0 .
\]
The final lower bound vanishes only for
\((s-w,R)=(8e+1,4e)\) or \((8e+2,4e+1)\).
Neither has \(R\equiv2\bmod4\), so \(k\ge R\) in these cases
and the actual bound is positive. Ground values agree, so generation
and \eqref{calc:122k} show that the quotient kills \(U_D^R\).
If the two labels already agree on \(U_D^{L_s}\), the full
corrections coincide.

In fact the restriction to \(U_D^{4e}\) is independent of the label.
For arbitrary labels ordinary on \(J_s\), take \(A=L'_s\).
Grade \(4e\) is supplied by ground units, and every comparison
above it uses \(k>4e\), giving \(-s+2A+k+g\ge k-4e>0\)
and \(A+k\ge J_s\).

In particular \(M_\beta(\theta)|_{U_D^{J_s}}\) is a character
\(\omega_\beta\) independent of \(\theta\). The fixed-coefficient
map \(\theta\mapsto\Lambda=\theta/M_\beta(\theta)\) has image exactly
the field labels with
\begin{equation}\label{calc:122l}
\fitmath{.86\linewidth}{\Lambda(1+y)=\psi_D(\beta y)\omega_\beta(1+y)^{-1}
                              \qquad(v_D y\ge J_s).}
\end{equation}
These labels are ordinary on \(m=(s+1)/2\) by \eqref{calc:122k}.
Given \eqref{calc:122l}, start with any arithmetic label ordinary on \(J_s\),
and iterate \(\theta_{i+1}=\Lambda M_\beta(\theta_i)\). Every
iterate is ordinary there, and the successive quotients first kill
\(U_D^{J_s}\), then descend by the preceding bounds to grade \(L_s\)
or below, and then become one. This proves existence and uniqueness.
No simultaneous ordinary restriction at \(J_s\) is imposed on
\(\Lambda\). For example at \(w=8e\) the discriminant has odd valuation
and \(\Delta_D\) has conductor \(2e+1\). In that range the ground
restriction of \(\omega_\beta\) can be essential.

\proofstep{6}{Unramified quadratic compatibility of the supplementary factors}\hypertarget{proofstep:3851990}{} 

Let \(H/F\) be unramified quadratic and \(D'=DH\). Pull \(\theta\)
back by norm. It remains ordinary on \(J_s\) since \(2J_s>s-w\).
Here \(Q_\theta\) includes the cubic in \eqref{calc:122c}, whereas \(Q\)
denotes its quadratic part. For \(x\) of grade at
least \(L_s\) put \(y=\Tr_{D'/D}x,\ z=N_{D'/D}x\).
Then
\begin{equation*}
\fitmath{.987\linewidth}{Q_{\theta'}(x)=\psi_D(-\beta z)Q_\theta(y+z)
         =\psi_D(-\beta z+\beta yz)\,Q_\theta(y),}
\end{equation*}
since \(2L_s\ge J_s\) gives \(Q_\theta(z)=1\), and all higher
cross terms vanish by \(4L_s+w>s\). Indeed
\(\Tr_{D'/D}(x^2)=y^2-2z\) and \(\Tr_{D'/D}(x^3)=y^3-3yz\).
Thus the term \(+\beta yz\) belongs to the cubic refinement,
and the quadratic part alone is \(\psi_D(-\beta z)Q(y)\).
This gives exactly the embedded \(u_D\) in \eqref{calc:122c}. Likewise
\(d_1\) embeds in \eqref{calc:117f}, because on \(J_0\) the additional norm
term has grade \(2J_0>-w\). We use the same \(a,\pi\) and the Teichm\"uller
formula over \(H\), so \(r_{\bar t}=\overline{r_t}\). For a ground
presentation of \((\beta+t)(\beta+\bar t)\), the quotient with these
two factors is an exact relation over \(H\). Applying \eqref{calc:122i}--\eqref{calc:122j}
and the partial-fraction trace argument to that relation makes the
two supplementary phases agree after tracing to \(F\). More
explicitly, the sums of the exponents with the conjugate shifts
already belong to \(D\) or \(F\). Their differences from the
ground sums have precisely the positive traced grades just proved,
using the ground trace \(\Tr_{D/F}\) on the invariant
elements. One does not infer equality of signs from the quadratic
restriction of a ground sign. For the formal Gaussian calculation one uses \eqref{calc:110b} on the purely quadratic part \(Q\), where it is the trace-square identity for every formal offset. The argument above separately identifies the actual embedded offset in \eqref{calc:122c}. Thus \eqref{calc:110c}--\eqref{calc:110e} give the formal ratio, and the compatibility of the two additional phases proves the same norm identity \eqref{calc:110a} for the full correction.
\end{proof}

\begin{lemma}[Transport of the prescribed midpoint character]\label{calcs:D2.2}
Let \(4e<w\le8e\), \(s>16e\) odd and \(m=(s+1)/2\).
In a compact class with these invariants the discrepancy
\eqref{calc:122l} can be imposed by changing the companion polynomial.
Two such presentations agree in polynomial weight at least
\(4+m+\lfloor w/2\rfloor\). Their fields identify with relative
coefficient precision \(L'_s\).
\end{lemma}
\begin{proof}
We use the preceding true-midpoint construction at odd \(s>16e,\ 4e<w\le8e\). Put \(J=J_s,\ L=L_s,\ I=I_s\) as in \eqref{calc:122a}--\eqref{calc:122b}. In particular \(J=m-\lfloor w/2\rfloor\ge4e+1\), \(I=J+2e\), and \(2L\ge J\). Let \(M_p\) be the arithmetic correction for any true ordinary label in the presentation with normalized uniformizer polynomial \(p\), restricted to \(U_D^J\). It is independent of that label by the contraction just proved. At the compact side one must impose \(M_p^{-1}\), not necessarily the trivial character, as the discrepancy on \(U_D^J\).

Take two monic uniformizer polynomials \(p,\widetilde p\) differing in weight at least \(r+4\), \(r\ge m\). The notation \(y\mapsto\widetilde y\) means transport by the two power bases, not a field isomorphism. We prove the precision rule
\begin{equation}\label{calc:123a}
\fitmath{.86\linewidth}{M_{\widetilde p}(1+\widetilde y)=M_p(1+y)
       \qquad(v_Dy\ge n,\ n\ge J,\ n+r\ge s).}
\end{equation}
We may assume \(n\le8e\) by the common kernel. Corresponding field operations, including inversion and multiplication by the respective \(\beta\)'s, agree relatively through grade \(r\) by \eqref{calc:116c} with \(r\) in place of \(m\). In particular the discrepancy of a product is of grade at least the sum of the grades plus \(r\), and the trace, elementary functions and norm of an input of grade \(v\) differ at degrees \(i=1,2,3,4\) by ground scalars of grade at least \(iv+r\). Indeed the multiplication matrices of the two inputs differ by chain order \(v+r\); in any principal minor the basis weights cancel. The same estimates hold when the two inputs already differ by relative grade \(r\).

Consequently the identification of principal units by the power bases is multiplicative modulo grade \(8e+1\). On either side the normalized uniformizer is \(\varpi_F^k\beta^\epsilon\) with the same \(k,\epsilon\). We may test \eqref{calc:123a} on the ground increments, the two odd lines, and the full increments of \eqref{calc:107q} with first grade one. Products with factors of grade less than \(J\) in that expression are evaluated with one choice of the full correction on each field, since the value of the product is independent of the choice. The two full products correspond modulo grade \(8e+1\).

For a ground increment of grade at least \(n\), use the discriminant representative \(N_Dp'(a)\). The two derivatives agree to relative grade \(r-w\), by \eqref{calc:116b} and the polynomial perturbation. Thus the discriminants have ratio of relative grade at least \(r-w\) by expanding the norms. The ground Hilbert pairing is trivial since \(n+r-w\ge s-w>8e\), in the \(D\)-grading. For the unit-pairing bound, let the two units be \(1+x,1+y\).
Then \(1-xy\) is a square since \(v_F(xy)>2e\). Apply the Steinberg
relation to \(x/(1+x)\) and \(x(1+y)/(1+x)\) when \(x\ne0\).
Their complements differ by this square, so division gives
\((1+y,1+x)_F=1\).

\proofstep{1}{Formal Gaussian comparison}\hypertarget{proofstep:3857240}{} 

We compute a change of increment on either odd line by \eqref{calc:118c} with the formal quadratic refinement of \eqref{calc:122c}. The increment either starts at zero or has grade one. Denote the change in the increment by a vector of odd grade \(k\ge n-1\); in particular \(k>4e\), since \(n\ge J\ge4e+1\) and \(k\) is odd. Write the formal sums, possibly after inverting the second line of \eqref{calc:118c} by complex conjugation, with phase
\begin{equation}\label{calc:123b}
\fitmath{.86\linewidth}{Q(x)\psi_F(-c\,e_2(Bx)),\qquad
 B=1\ \text{or}\ \beta,\quad
          v_D(cB^2)\ge1-s,\quad v_D(\Delta c\, B^2)=k-s .}
\end{equation}
Here \(c,\Delta c\in F\); take \(c=0\) at zero increment. For the second line one takes the complex conjugate of the whole ratio and restores it after comparison. The formal polar on \(v_Dx\ge L\) is the raw pairing with coefficient \(\beta+cB^2\): the extra trace product has grade at least \(1-s+2L+2w\ge1+w-4e>0\).

On grade \(J\), \(Q\) is one and the remaining phase in \eqref{calc:123b} is additive. Represent \(\psi_F(c e_2(By))\) there by \(\psi_D(dy)\) with \(v_Dd\ge-s+L\), since the phase is trivial at \(I\). The polar selects the coset
\begin{equation*}
\fitmath{.987\linewidth}{x_c+\pp_D^{L'_s},\qquad
                x_c=d/(\beta+cB^2).}
\end{equation*}
The perturbation \(\psi_F(-\Delta c\,e_2(Bx))\) is constant on every such coset inside grade \(L\). The pure difference term has grade at least \(k-s+2L'_s+g\ge k-4e>0\); its polar with \(x\) has grade at least \(k-s+L+L'_s+w\ge k-2e>0\). Consequently, in the notation of the preceding proof,
\[
 \frac{S_{c+\Delta c}(Q)}{S_c(Q)}
       =\psi_F(-\Delta c\,e_2(Bx_c)).
\]
This ratio is one at \(c=0\), where we take \(x_0=0\).
In \eqref{calc:107q} the second unit therefore contributes one
to the formal part. The first divided by the third gives the
inverse of this ratio on the first line and its conjugate inverse
on the second. Only the centre for the initial increment is needed.

In the new field the additive phase defining \(d\) has the same values on corresponding \(y\) at grade \(J\), because \(1-s+2J+r>0\). The error in the trace of \(dy\) is of grade at least \(v_Dd+v_Dy+r\). Therefore its character on that ideal can be represented by a coefficient of grade at least \(-s+L+r-w\): it vanishes on grades \(v_Dy\ge1+s-L-r\) within the ideal, and one uses the raw dual ideal (or zero if already trivial). Thus \(d\) transports with error of grade at least \(-s+L+r-w\), and the two centres agree to grade \(L+r-w\). Combining the respective estimates for the change of polynomial, the pure change of centre and the polar term, the changes of exponent have lower bounds
\begin{equation}\label{calc:123c}
\fitmath{.86\linewidth}{k-s+2L+r,\qquad k-s+2L+2(r-w)+g,\qquad
                      k-s+2L+(r-w)+w .}
\end{equation}
The first and last are at least \(k+r-w-4e>0\). The middle is at least \(k+2r-2w-8e\ge2s-n-1-2w-8e>0\) since \(n\le8e,\ w\le8e,\ s\ge16e+1\). This proves the formal part of \eqref{calc:123a}, including the two close arguments in \eqref{calc:107q}.

\proofstep{2}{Supplementary characters}\hypertarget{proofstep:3860095}{} 

The cubic character is trivial at these grades by \eqref{calc:122j}, since \(J>4e\ge g\). For the norm character first compare \(d_1=d(1)\) in the two fields. On \(J_0\) use \(\psi_F(e_2(y))\) in \eqref{calc:117f}. This avoids losing the valuation of two in transporting a half-square. The phases agree by \(2J_0+r>0\). Applying the trace-duality argument for \(d\) just given, we may transport \(d_1\) with error of grade at least \(-H_0+r-w\). Its norm \(C\) thus transports with error of grade at least \(-4H_0+r-w\), in quartic grading.

We use the combined exponent \(-C\beta^2T/P'(\beta)\) following \eqref{calc:122j}. For a unit \(1+y\) on the two odd lines the logarithmic derivative \(T\) equals \(\pm y/(1+y)\). For \eqref{calc:107q} it is, with the same sign,
\begin{equation*}
\fitmath{.987\linewidth}{\frac{y}{1+y}+\frac{z_1}{1+z_1}-\frac{y+z_1}{1+y+z_1}
       =\frac{y z_1(2+y+z_1)}
                  {(1+y)(1+z_1)(1+y+z_1)} .}
\end{equation*}
Thus it has grade at least \(n\) with transport error at least \(n+r\). The coefficients of \(P\) transport with the elementary-function bounds already proved, so \(P'(\beta)\), of grade \(-3s+w\), transports with relative precision at least \(r-w\). Taking the trace of the transported exponent and allowing the trace error itself gives difference of grade at least
\(s-4H_0+n+r-w\ \ge\ 2s-3w-8e>0 .\)
This proves \eqref{calc:123a} for all generators and hence for the entire indicated subgroup.

\proofstep{3}{Solving the prescribed compact discrepancy}\hypertarget{proofstep:3861587}{} 

In \eqref{calc:116b} write \(v\) for the last-column displacement and \(p_v=p-V\). Put \(\alpha_*=\lfloor w/2\rfloor=m-J\). Work on the finite additive quotient
\(\pp_D^{m+4}/\pp_D^{m+\alpha_*+4}.\)
Let \(\mathcal E\) be the initial compact discrepancy as in \eqref{calc:116d}. Under the power basis identifications define \(\mathcal T(v)\) to be the unique vector in this quotient whose pairing \eqref{calc:116e} represents
\begin{equation}\label{calc:123d}
\fitmath{.86\linewidth}{y\longmapsto\mathcal E(y)M_{p_v}(1+y_v),
                          \qquad v_Dy\ge J .}
\end{equation}
Here \(y_v\) is the corresponding vector in the new field. The right side is additive since \(2J\ge8e+1\) and \(2J>s-w\); it kills grade \(m\). The pairing is perfect by \eqref{calc:116e}. Formula \eqref{calc:123a} proves well-definedness in the quotient, because \(J+m+\alpha_*=s+1\).

If two displacements agree through grade \(r+4\), in the sense that their difference belongs to \(\pp_D^{r+4}\) with \(m\le r<m+\alpha_*\), the quotient of their characters in \eqref{calc:123d} kills grade \(s-r\ge J\), by \eqref{calc:123a}. The corresponding difference of outputs therefore belongs to grade \(s+5-(s-r)=r+5\) by \eqref{calc:116e}. Thus \(\mathcal T\) has a unique fixed point by finite iteration. At that point \eqref{calc:116d} gives exactly the prescribed inverse discrepancy in \eqref{calc:122l}. This constructs a compact presentation of the required form without assuming the original field survives.

For two such presentations of isomorphic compact inductions, first use the common-chain argument of \eqref{calc:116a} to put the second polynomial in the family of the first, with \(v\) of grade at least \(m+4\). Specifically, after intertwining on the common chain, take the
two power bases on the same vector of grade zero. The change
belongs to \(1+\frP^m\), as in the proof of \eqref{calc:116a}.
The two extended characters thus agree on the common compact
group in companion coordinates. In particular the second label
is precisely the transported one. Both \(0\) and \(v\) therefore solve the same fixed-point problem \eqref{calc:123d}. Their difference has grade at least \(m+\alpha_*+4\). This gives exactly the improved polynomial precision in \eqref{calc:116a}, now for the prescribed possibly nontrivial discrepancy. In particular the fields identify and the coefficients agree to relative grade \(m+\alpha_*-w=L'_s\) by nearest-root comparison.
\end{proof}

\begin{proposition}[Intrinsic inversion and lower scalar twists above the midpoint bound]\label{calcs:D2.3}
For every finite \(F/\mathbf Q_2\) and odd \(s>16e\), the
scalar construction is intrinsic on isomorphism classes and
compatible with lower scalar twists. The arithmetic line can be
recovered on a common subgroup. The compact and arithmetic maps
are inverse on classes and their scalar-twist orbits, including
the overlap of the adapted and true-midpoint descriptions.
They preserve determinants, signed scalar factors and the factors
of unramified quadratic inductions.
\end{proposition}
\begin{proof}
Keep \(s>16e\) odd. At \(w\le4e\) use \eqref{calc:112a} with the original
ordinary grade \(m=(s+1)/2\). At \(w>4e\) use \eqref{calc:122a}--\eqref{calc:122l} and
the companion transport above. The following checks complete the
passage to isomorphism classes.

\proofstep{1}{A common subgroup recovering the arithmetic lines}\hypertarget{proofstep:3864605}{} 

We use \(L,r,W,w_0\) from \eqref{calc:111a}, \eqref{calc:112g}, so \(L/F\) is the normal
closure, \(r=e(L/D)\) and \(W=rw+w_0\). Write \(b_*\) for its last
permutation upper break. Then
\begin{equation}\label{calc:124a}
\fitmath{.86\linewidth}{b_*\le3e,\qquad \max b_{ij}\le4e .}
\end{equation}
For a primitive quartic use \eqref{calc:114g} and \(w<6e\). For a tower
\(D/R/F\) let \(b,j\) be the breaks of the quadratic steps
\(D/R,R/F\), so \(b\le4e,\ j\le2e,\ w=b+2j\). Over \(R\) the
normal closure is generated by the quadratic field and its
conjugate, both of break \(b\). Thus the subgroup theorem for
\(R/F\) bounds \(b_*\) by
\(\max(j,(b+j)/2)\le3e\). The second bound is \eqref{calc:114g}.

Every inducing character of Swan \(s-w\) has an ordinary coefficient
of grade \(-s\) on the chosen group. Indeed twice its grade exceeds
\(s-w\) and \(s-w\ge m\). The induction is irreducible by the odd
Swan argument after \eqref{calc:107q}, since \(s/4>b_*\). We show that the
subgroup
\begin{equation}\label{calc:124b}
\fitmath{.86\linewidth}{W_F^{\,s/4-e}}
\end{equation}
simultaneously recovers all four lines. Its index in the upper
numbering is greater than \(b_*\) and at most \((s-b_{ij})/4\)
for each pair. It suffices to separate that pair at
\(a_{ij}=r(s-b_{ij})-W\) on \(L\), by \eqref{calc:111a}.

For the direct norm comparison of \eqref{calc:112g}, the traces into either
inducing field have grade at least \(\lceil s-w-b_{ij}\rceil\).
This reaches \(J_s\) since \(s-w>8e\) and \(b_{ij}\le4e\).
At \(w\le4e\) it also reaches \(m\), since \(s-8e\ge m\).
For all pairs with \(w_0=0\),
\(2a_{ij}/r-(s-w)=s-w-2b_{ij}\ge s-16e>0 .\)
When \(w_0>0\) the closure is dihedral of order eight, \(r=2\),
and \(w_0\le b\le4e\) by \eqref{calc:112g}. A point stabilizer exchanges
the two letters in the other block. Their two increments from the
chosen letter are therefore equal to \(j\), since the within-block
increment is \(b\) and the sum is \(w\). For a cross-block pair
we have
\(2a_{ij}/r-(s-w)=s-b-4j-w_0\ge s-16e>0 .\)
Thus all nonlinear norm terms vanish for the indicated pairs.
The raw coefficient difference has grade \(r(-s+b_{ij})\), so the
quotient is nontrivial at \(a_{ij}\).

For a within-block pair in the wild dihedral case, the two letters
have the same stabilizer and hence the same inducing field. First
take their ratio there. Its last grade is \(s-w-b\), because both
characters are ordinary there and the coefficient difference has
grade \(-s+b\). Since \(s-w-b\ge s-12e>4e\ge w_0\), restriction
to \(L\) has last grade \(r(s-w-b)-w_0=a_{ij}\) by the upper
subgroup theorem. This avoids charging a second nonlinear norm
term at the within-block distance. These calculations prove \eqref{calc:124b}.
Its simultaneous eigenspaces and the stabilizer of one line recover
the inducing pair up to conjugacy as in \eqref{calc:111a}.

We spell out a second uniqueness assertion used here. At a
fixed ordinary compact coefficient \(\beta\), equality of central
characters and of all signed scalar factors determines the compact
label. The standard factor gives its value at \(\beta\).
At each positive height choose a scalar with the indicated
ordinary coefficient \(t\), by extension from its ordinary group.
In the lower formula the only unknown is the value at \(\beta+t\),
and in the upper formula it is the value at \(1+\beta/t\).
The latter gives the same endpoint by the central character.
For \(v_Ft\ge0\), the quotient of \(\beta+t\) by \(\beta\) belongs
to \(U_D^m\), where the two labels already agree.
Generation by \eqref{calc:107p}--\eqref{calc:107q} proves the assertion.
In particular no comparison with a ramified rank-two test
enters this uniqueness argument.

For \(w>4e\), two ordinary coefficients of one arithmetic character
on \(J_s\) differ relatively by grade at least
\(s+1-w-J_s=L'_s>4e\). Thus their normalized uniformizer polynomials
agree to weight at least \(4+w+L'_s\ge m+4\), by the three conjugate
distances as in \eqref{calc:111b}. Power-basis transport puts the first inverse
compact type at the second coefficient, and fixed-coefficient
separation identifies it with the second inverse type from its
central character and all scalar factors. Conversely, two isomorphic
compact types have the same \(w\) by \eqref{calc:116a}. The improved companion
precision for the two prescribed-discrepancy presentations identifies
their fields and gives relative coefficient precision at least
\(m-\lceil w/2\rceil=L'_s\). Thus the first arithmetic label is
ordinary at the second coefficient too. Fixed-coefficient compact
separation there, followed by the inverse \eqref{calc:122l}, identifies the two
arithmetic labels. This proves independence in both directions as
in \eqref{calc:111a}, and at \(w\le4e\) use \eqref{calc:112a} directly.

\proofstep{2}{Lower scalar twists with a displaced arithmetic coefficient}\hypertarget{proofstep:3868608}{} 

Let \(w>4e\), and twist by a scalar \(\chi\) of height \(h<s/4\)
and ordinary coefficient \(q\). For a tame or unramified twist put
\(q=0\). The compact translate is ordinary at \(B=\beta+q\) on
the matrix group of grade \(m\), as in \eqref{calc:111a}. The arithmetic
translate \(\theta'=\theta(\chi\circ N_D)\) is ordinary on \(J_s\)
at
\begin{equation}\label{calc:124c}
\fitmath{.86\linewidth}{B'=\beta+q+d(q).}
\end{equation}
Indeed on \(J_s\) the whole norm increment reaches the ground
ordinary ideal by \eqref{calc:122d}, \(3J_s+w>s\) and \(4J_s>s\). Only the
trace and the quadratic term can contribute, and \eqref{calc:117f} represents
the latter as \(d(q)\). We use \(d(0)=0\).
Since \(2h\le(s-1)/2\) for a wild lower twist,
the relative change from \(B\) to \(B'\) has grade
\[
 \ell=v_D(B'-B)+s\ge s-2h-H_0\ge m-H_0
    =L_s+(w\bmod2).
\]
For zero change the conclusion below is immediate.

This displacement is sufficient for power-basis transport even if
\(\ell\) is below one or more conjugate distances. Let \(a,a'\) be the
corresponding normalized uniformizers and write the three increments
from \(a\) in decreasing order as \(b_1\ge b_2\ge b_3\). We have
\(b_2=b_3\). Indeed the relation of distance strictly closer than
the farthest distance is invariant and partitions the four roots
into equal blocks of size at most two. Hence at least two other
roots realize the farthest distance. Using \(\sum b_i=w\) and \eqref{calc:124a},
\begin{equation}\label{calc:124d}
\fitmath{.86\linewidth}{\begin{aligned}
 v_D(p_a(a'))&\ge4+\ell+\sum_i\min(\ell,b_i)\\
       &=4+\min(4\ell,\,2\ell+w-b_1,\,\ell+w)\ \ge\ 4+m .
 \end{aligned}}
\end{equation}
In fact \(4L_s\ge2s-2w-8e\ge m\),
\(2L_s+w-b_1\ge s-8e\ge m\), and \(L_s+w\ge m\).
The last inequality also follows from \(L_s=m+\alpha-w\)
with \(\alpha\) as in \eqref{calc:122a}.

Indeed \(a'/a=(B'/B)^\epsilon\) for the common choice
\(\epsilon=\pm1\), so \(v_D(a'-a)=1+\ell\).
The polynomial \(p_a-p_{a'}\) has degree at most three. Its terms
at \(a'\) have distinct grades modulo four, so \eqref{calc:124d}
bounds each term by grade \(4+m\) or higher. The last column
therefore changes by chain order at least \(m+1\) and multiplication
by \(B\) by order at least \(m-s=1-m\) in the new basis.
This is precisely the trace annihilator in \eqref{calc:111b}.
Thus \eqref{calc:116c} transports the compact translate to an
ordinary type at \(B'\) on the same compact group after conjugation.
Its central character and all scalar comparisons agree with the
compact inverse of \(\theta'\) at \(B'\), by composing the original
comparisons with \(\chi\). Fixed-coefficient separation identifies
the labels. This proves equivariance for every lower twist.
At \(w\le4e\) the original argument of \eqref{calc:112a} suffices. Since two
minimum-Swan members of the same scalar orbit differ by just such
a lower twist, the construction is consistent on the whole orbit.

\proofstep{3}{Inverse maps at odd Swan above \(16e\)}\hypertarget{proofstep:3871072}{} 

For arithmetic exhaustion we can use just the independent
projective calculation \eqref{calc:129a} below. A primitive quartic has
Swan at most \(10e-1\). In a proper induction the residue degree
divides the Swan conductor by the induction formula, so the
inducing extension is totally ramified. If the inducing space
has dimension two over a quadratic step of break \(j\), its Swan
is \(s-2j>12e\). A primitive quadratic there has Swan at most
\(6(2e)-1\) by the same calculation. Induction in stages thus
gives a line over a totally ramified quartic, of Swan \(s-w\).
This uses only the ramification and commutator argument proving
\eqref{calc:129a}. On the compact side use the ordinary odd compact
classification. The determinant, signed scalar tests and unramified
quadratic inductions agree by \eqref{calc:112a} and
\eqref{calc:122a}--\eqref{calc:124a}. Irreducibility and the strict depth orders give the conductor and Euler-factor comparisons as before.
For \(s>20e\) the maps agree with those of
Proposition~\ref{calcs:D1.68}. For \(w>4e\) one may choose the arithmetic coefficient on \(J_s\) in that construction, since its ordinary law then holds on the required later grade. Compact separation at that coefficient identifies the two inverse compact labels, because both give the same determinant and scalar factors. For \(w\le4e\) the construction is unchanged.
\end{proof}

Lemma~\ref{calcs:D1.69} now gives the comparison for all
translates of matched quadratic cores with \(3b_0\le s\).
This includes all primitive tests when \(s\ge18e-3\).
We treat the remaining tests for \(16e<s\le20e\) in
Proposition~\ref{calcs:D2.7}.

\subsection{The joint integral and supplementary phases}

\begin{lemma}[A test-dependent bound for the true-midpoint joint comparison]\label{calcs:D2.4}
Consider the true-midpoint quartic construction for odd
\(s>16e\) and \(4e<w\le8e\). Let a common-field ramified quadratic
core of odd Swan conductor \(b\ge4j+1\) be translated by a scalar
of height \(h\). Put \(B=j/2\). The signed comparison holds if
\begin{equation}\label{calc:125a}
\fitmath{.86\linewidth}{t=\max(s/4,b/2,h)>4e+B.}
\end{equation}
\end{lemma}
\begin{proof}
Use the true-midpoint construction
\eqref{calc:122a}--\eqref{calc:122l}, the two arithmetic coefficients
of \eqref{calc:121a} and the scalar configurations of \eqref{calc:108a}.
Write \(D_0=s/4,\ A=w/4,\ W=A+\ell\), with \(d,z\) as in
\eqref{calc:121b}.
Thus \(A>e\ge B,\ 2\ell\le B,\ W\le 2e+B/2\). We show that the joint quotient has exactly both supplementary factors of the new source correction evaluated at \(N_H(\beta+d)\). This includes a scalar-leading \(t\) even if \(D_0\) alone does not satisfy \eqref{calc:125a}.

\proofstep{1}{The arithmetic integral}\hypertarget{proofstep:3873609}{} 

Retain \(X=(t-W-e)/2,\ Y=(t-W)/2\) and the cutoffs in \eqref{calc:121c}--\eqref{calc:121f}. The same ordinary calculation works. On the residual lattice the source trace reaches the grade \(L_s\) in \eqref{calc:122b} since \(X+\ell\ge(D_0-A-e)/2\). Its refinement is now the cubic one of \eqref{calc:122c}. The \(H,F\) trace bounds are unchanged. The three second coefficients are still ordinary since
\(t>A+2\ell+2e,\qquad t>B+4e,\qquad t>4e .\)
In particular the same factoring at \(1+S_{1,K}\) is valid. For the upper terms of the scalar norm, degrees five and seven are killed by \(5X+W>t\), and degree eight by \(8X>t\). In degree six write
\(S_{6,F}=\Tr_{H/F}(T_4\bar T_2)+N_H T_3 .\)
This adds at least \(W-e\) to the order \(6X\), since \(2(W-B)\ge W-e\), and \(6X+W-e>t\). In particular all these inequalities use only \(W\le2e+B/2\) and \eqref{calc:125a}. The degree-four norm terms are ordinary as well. Over \(H\) use \(4X>(t-B)/2\). Over \(F\), the expression for \(S_{4,F}\) after \eqref{calc:121e} gives order at least \(4X+\min(B,2\max(0,W-B-e))>t/2\); the two sufficient inequalities are \(3t/2>2W+2e-B\) and \(3t/2>4e+2B\). The denominator errors still vanish by \(4X+2(W-a_K)>t-a_K\) and \(5X+W>t\).

For the cubic terms the source contribution \(-\beta S_{1,D}^3/3\) in \eqref{calc:122c} cancels its trace-cube term exactly. The two other trace cubes are killed since \(3X+3(W-B)>t-B\) and \(3X+3W>t\). This gives precisely \eqref{calc:121e}. Its cubic is constant on the selected coset by \(2X+Y+W>t\), using \(t>W+2e\).

Set \(D_*=W-B-e,\ K_*=2W+2e-B-t\) as in \eqref{calc:121g}, now with just
\(K_*<2D_*,\qquad D_*\le e .\)
Whenever \(K_*\ge0\) or \(W+3e\ge t\), one has \(D_*>0\). This implies that \(E/H\) is a totally ramified quartic. If the quadratic character is split or unramified on \(D\), it has the same break as the character of a quadratic intermediate field. Indeed its restriction to \(W_D\) is either trivial or the unramified quadratic character, which is the restriction of the unramified quadratic character of \(F\) because \(D/F\) is totally ramified. In either case, after at most this unramified twist the character cuts out a quadratic intermediate of break \(j\). Then \(w\le2j+4e\) and \(W=A\le B+e\), a contradiction.

The norm constancy on the selected coset in \eqref{calc:121f} still holds. In the four varying terms the gains are at least \(W-B\) in degrees one and three, \(e+D_*\) in degree two, and \(2e\) in degree four, hence all \(\ge2D_*>K_*\). The variation of \(N_H T_2\) still vanishes since \(\min(2t-B-3e,2t-2B-2e)>t\). The Gaussian variation \eqref{calc:121h}--\eqref{calc:121i} goes through unchanged. More precisely \(v(u-1)\ge t/2-B>e,\ v(u-1)+A>2e,\ t/2-B-e-\ell>0\), which suffice for norm squareness, the pure Gaussian variation and substitution of \(d_1=d(1)\). For the final trace-square in that argument use \(t/2+W-2B-2e>0\) if \(W>3B/2\). Otherwise \(2X=t-W-e>t/2\) directly, since \(t/2>2e+B/2\ge W+e\). Thus \(qN_H T_2\) is again killed.

\proofstep{2}{The quartic and cubic supplements}\hypertarget{proofstep:3876679}{} 

If \(K_*\ge0\) or \(W+3e\ge t\), use \eqref{calc:121j} with the norm precision improved to \(2D_*\). Indeed use the construction \(r_d=A'+B'\pi^2\) from \eqref{calc:122g} in the totally ramified quartic \(E/H\), now of relative normalized wild different \(W-B\). Its Eisenstein coefficient bounds and the identity
\begin{equation*}
\fitmath{.987\linewidth}{N_{E/H}r_d=((A')^2-p_2A'B'-\pi_H(B')^2)^2+
                     A'B'(p_1B'-p_3A')^2}
\end{equation*}
give \(v(N_{E/H}r_d/d^2-1)\ge2D_*\). Here \(p_i\) are the coefficients for \(\pi\) and \(\pi_H=-N_{E/H}\pi\). More explicitly the inner expression divided by \(d\) differs from one by order at least \(D_*\), its square gains \(2D_*\) since \(D_*\le e\), and the last summand divided by \(d^2\) has order at least \(W-B\ge2D_*\). This uses the unrounded bounds of \eqref{calc:122g}, with the valuation normalized on \(F\). The first and last bounds in \eqref{calc:121j} are unchanged. For \eqref{calc:121k}, the four relative gains exceed \(K_*\) as before by
\begin{equation*}
\fitmath{.987\linewidth}{W-B\ge 2D_*,\quad A-B>K_*,\quad 2e-2\ell>K_* .}
\end{equation*}
The last two use \(t>A+2\ell+2e\) and \(t>2A+4\ell-B\). This proves the same norm supplement \(\psi_H(-Cd^3/P(-d))\). When \(K_*<0\) both norm phases are trivial.

For the cubic suppose first \(W+3e\ge t\). The last estimate of \eqref{calc:121j} gives
\begin{equation}\label{calc:125b}
\fitmath{.86\linewidth}{\psi_E(-zx_*^3/3)
       =\psi_E\left(-\frac{d_1^3 d\,r_d}{3z^2}\right).}
\end{equation}
Indeed the required gain over the order \(3X-t\) is strictly greater than \((W+3e-t)/2\). Both \(D_*/2\) and \((e-\ell)/2\) exceed this number by \eqref{calc:125a} and \(t>A+2\ell+2e\), and the substitution \(r_d^2\mapsto d\) gains \(D_*\). If \(W+3e<t\), the cubic on the left is one.

Take any signed ground presentation \(g_0\prod(\beta+t_i)^{m_i}=N_H(\beta+d)\) and let \(S=\sum_i m_i t_i r_{t_i}/(\beta+t_i)^2\) as in \eqref{calc:122i}. The exact relation with the two conjugate shifts gives
\begin{equation}\label{calc:125c}
\fitmath{.86\linewidth}{\beta S^2\equiv
       \Tr_{E/D}\frac{\beta d^3}{(\beta+d)^4}
                                      \pmod{v\ge A-e}.}
\end{equation}
In fact apply the argument of \eqref{calc:122i}--\eqref{calc:122j} to the rational function of value one obtained by dividing the presentation by \(N_H(X+d)\). In the logarithmic derivative replace the denominators for \(d,\bar d\) by \(b_4+d^4,b_4+\bar d^4\) to relative order \(A-e\), exactly as for the ground shifts, since \(v\beta\ne v d\). After taking the sum over \(d,\bar d\) each of the four coefficients is ground. Their four distinct valuation classes give the same projection to the term with \(\beta d^3\). No square-root approximation of \(d\) was needed for this projection.

When \eqref{calc:125b} applies put \(S'=\Tr_{E/D}(d r_d/z^2)\). Then \(\beta(S')^2\) agrees with the right side of \eqref{calc:125c} to order at least
\(t-D_0+\min(e,D_*).\)
Indeed the doubled product gains \(e\), the square-root approximation gains \(D_*\), and the terms already have order \(\ge t-D_0\). The two error bounds exceed \(A+3e-D_0\) by
\(D_0-4e\) and \(t-4e-B+\ell\), respectively,
since \(D_*\le e\). The cross term of \(\beta(S-S')^2\) gains \(e\) since \(vS,vS'\ge D_0/2\). Therefore
\(v(S-S')>(A+3e)/2,\qquad v(d_1^3(S-S'))>-A .\)
This identifies \eqref{calc:125b} with the cubic correction of the ground presentation by trace transitivity. In the other case \(W+3e<t\), the right side of \eqref{calc:125c} has order \(\ge t-D_0>A+3e-D_0\), giving the same conclusion with \(S'=0\). This proves both supplements in \eqref{calc:122h} in the joint comparison throughout \eqref{calc:125a}, without imposing a lower bound on the scalar height beyond its declared orientation.

\proofstep{3}{Cancellation of supplements in the signed comparison}\hypertarget{proofstep:3880573}{} 

Thus for every such test the additional joint phase is precisely the full supplementary character \eqref{calc:122h} at \(N_{E/D}z\). Indeed for the quartic part the logarithmic derivative and projection argument of \eqref{calc:121b} applies with \(d_0=0\). For the cubic part use \eqref{calc:125c}. The ordinary test corrections and ground scalar denominator are unchanged. The two supplements cancel in \eqref{calc:108b}, leaving exactly the formal identity \eqref{calc:109i}. Equations \eqref{calc:124c}--\eqref{calc:124d}
account for the lower twists and complete the comparison
under \eqref{calc:125a}.
At \(w\le4e\) we have $s>4w$. Step~5 of the proof of
Proposition~\ref{calcs:D1.61} therefore covers these tests without the last condition. In particular every such translated test is settled if \(s>16e+2j\). This does not assert the comparison at equality for an integral leading scalar, or for smaller maxima, on the larger-different fields.
\end{proof}

\begin{lemma}[Evaluation of the joint supplementary phase on one coset]\label{calcs:D2.5}
At odd \(s>16e\) and $w>4e$, with the true arithmetic coefficients and a ramified quadratic inducing test of odd Swan conductor \(b\ge3j\), the ratio of the actual joint stationary factor to its Gaussian model is constant on the stationary coset. It is the product of the cubic trace phase and the quartic norm phase evaluated at one representative, independently of the positive measure normalization.
\end{lemma}
\begin{proof}
Let \(s>16e\) be odd, \(A=w/4>e,\ B=j/2,\ W=A+\ell,\ 0\le2\ell\le B\le e\).
We use \(\beta,c,q,z=\beta+c+q,\ d=c+q,\ t=-vz\) as in \eqref{calc:121b},
allowing any arithmetic test of odd \(b\ge3j\) with the ordinary
coefficient of \eqref{calc:121a} and an offset satisfying the quadratic identity
on its ordinary group. Thus \(t>4e\); the three nonzero depths are
distinct. For the source take the refinement \eqref{calc:122c}, and write
\begin{equation*}
\fitmath{.987\linewidth}{X_0=(t-A-e)/2,\quad Y=(t-W)/2,\quad
  \Psi(x)=\psi_E(zx^2/2-Ux),\qquad
  \mathcal A(x)=\psi_E(zx)/\Phi(1+x).}
\end{equation*}
We use \eqref{calc:121f} to define \(L\) by the restriction to \(v y>Y\). In this
section assume just the estimate
\begin{equation}\label{calc:126a}
\fitmath{.86\linewidth}{v x_*\ge X_0,\quad x_*=L/z.}
\end{equation}
The estimates apply to every field component; in inequalities on
an algebra \(v\) denotes the minimum. We will remove \eqref{calc:126a} below.

\proofstep{1}{The scalar norm of the second coefficient}\hypertarget{proofstep:3883135}{} 

Under \eqref{calc:126a}, we have
\begin{equation}\label{calc:126b}
\fitmath{.86\linewidth}{v e_{2,E/H}(x_*)>t/2.}
\end{equation}
This assertion concerns the formal centre alone. It suffices to
remove the term \(\psi_F(-qN_H e_{2,E/H}(x_*))\) of the phase once localization at that centre has been proved.

For \(\delta\in H\) with \(v\delta\ge-t/2-B\), use \eqref{calc:121h}.
The perturbation is constant on the selected coset because
\(2Y+W+v\delta-e>0\) and \(X_0+Y+W+v\delta>0\).
The centre changes by order \(\ge Y\) since
\(v(\delta/z)\ge t/2-B>e\).
Here are the two uses of the different in this variation.
Expand \(1/z\) and \(1/(z+\delta)\) about their unique dominant
summand. Each monomial is a product of an element of \(D\)
and one of \(H\), as is each term of \(U^2\). On these products
the trace to \(H\) gains \(A\), even in the split algebra.
Thus the offset exponent in \eqref{calc:121h} has traced order at least
\[
 (-t/2-B)+2t-(t+A+e)-e+A=t/2-B-2e>-B .
\]
For \(u=1+\delta/z\) the linear term of \(N_{E/H}u-1\) has
order at least \(t/2-B+A>2e\), and the higher terms have
order at least \(t-2B>2e\). Thus the norm is square.
For \(\delta\ne0\), Steinberg gives
\((u,z)_E=(u,-\delta)_E=(N_{E/H}u,-\delta)_H=1\).
The Weil index multiplication law and translation in the pure
Gaussians at \(1,u\), using \(v(u-1)>e\), give
\[
 \psi_E(\delta x_*^2/2)=\frac{\gamma_E(u)}{\gamma_E(1)}
            =\psi_E((u-1)d_E(1)^2/2).
\]
The equality is immediate for \(\delta=0\).
For the only substitution that needs a stronger estimate let
\(a=d_E(1)-d_D(1)\), using \eqref{calc:121i} so \(v a\ge-A/2-\ell\).
In the quadratic algebra over \(D\),
\(a^2=(\Tr_{E/D} a)a-N_{E/D}a .\)
The first term gains \(\ell\) above \(2v a\), hence its contribution
after multiplying by \((u-1)/2\) is killed with margin
\(t/2-B-e>0\) over the raw \(E\)-conductor. For the second term
expand \(1/z\) geometrically into controlled products from \(D,H\).
The norm lies in \(D\), so the trace to \(H\) gains \(A\), with
margin \(t/2-2\ell-e>0\). The doubled mixed term has order after
multiplication at least \(t/2-B-A-e/2-\ell\), strictly above
\(-W\). The term \(d_D(1)^2\) is killed with the same trace gain
as in \eqref{calc:121i}, again with margin \(t/2-2e>0\). Thus the left side is one.

For the remaining trace square use the midpoint equation rather
than the crude valuation of \(\Tr_{E/H}x_*\).
For \(y\in H\) of order \(>(-t-A-B+e)/2\), we have \(v(y/z)>Y\)
since \(e+\ell\ge B\). Consequently
\begin{equation*}
\fitmath{.987\linewidth}{\psi_H\big(y\Tr_{E/H}((U-L)/z)\big)
     =\psi_H\big(y^2\Tr_{E/H}(z^{-1})/2\big)=1 .}
\end{equation*}
The last equality follows from \(v\Tr_{E/H}(z^{-1})\ge t+A\)
by the geometric expansion. Duality over \(H\) gives
\(v\Tr_{E/H}((U-L)/z)\ge(t+A-B-e)/2 .\)
The same bound holds for \(U/z\) with \(B\) omitted, by expansion
and the offset bound \(v u_K\ge-(t+a_K+e)/2\).
Therefore \(v T_1(x_*)\ge(t+A-B-e)/2\), giving
\(v(\delta T_1(x_*)^2/2)+B\ge t/2+A-B-2e>0 .\)
Combining the two half-squares gives
\(\psi_H(\delta T_2(x_*))=1\) for all \(v_H\delta\ge-\lfloor t\rfloor-j\).
The annihilator for the raw conductor \(\pp_H^{1-j}\) is
\(\pp_H^{1+\lfloor t\rfloor}\), giving the strict bound \eqref{calc:126b}
also at integral \(t\).

\proofstep{2}{The centre estimate and the two required evaluations}\hypertarget{proofstep:3885795}{} 

In fact \eqref{calc:126a} is automatic. Set
\(G=t-W-X_0=(t-A+e-2\ell)/2>Y .\)
The bound \(vU\ge-(t+A+e)/2\) gives \(v(Uy)>-W\) for \(v y>G\).
We use \(y^2=(\Tr_{E/D}y)y-N_{E/D}y\).
The first term in the half-square multiplied by \(z\) is killed
since \(2G+\ell+W-t-e=0\) and \(v y>G\). For the other term,
\begin{equation*}
\fitmath{.987\linewidth}{v\Tr_{E/D}z
       =v(2\beta+\Tr_H c+2q)\ge-t+B .}
\end{equation*}
It is killed over \(D\) since \(2G+A+B-t-e=B-2\ell\ge0\).
Thus \(\Psi=1\) on \(v y>G\), and trace duality gives
\(vL\ge-W-G=X_0-t\). This proves \eqref{calc:126a} and hence \eqref{calc:126b}.

We evaluate \(\mathcal A\) on \(v x\ge Y\) and at \(x=x_*\).
In both calculations \(v x\ge X_0\), and with
\(T_i=S_{i,H}(x)\) as in \eqref{calc:121d} we have
\(vT_1\ge(t+A-B-e)/2>(t-B)/2,\qquad vT_2>t/2 .\)
At the centre this is the preceding calculation. On the other
set use \(vT_1\ge Y+W-B\) and
\(vT_2\ge 2Y+W-B-e=t-B-e\), which give the asserted bounds.

Here are the details of the norm expansion on these sets. The
source trace reaches the domain in \eqref{calc:122c} by
\(X_0+\ell\ge(s/4-A-e)/2\), using the rounded quartic grade.
Its norm coefficient of degree two reaches the ordinary group by
\(2X_0>(t-A)/2\). All four test coefficients are ordinary.
For the last two use \(3X_0+W-B>(t-B)/2\) and \(4X_0>t/2\).
The ground coefficients are ordinary as well. The first two
have orders at least \(X_0+W>t/2\) and
\(2X_0+W-e>t/2\). The third has order at least
\(3X_0+W>t/2\), and the higher ones at least \(4X_0>t/2\).

As in \eqref{calc:121e} factor each norm at \(1+S_{1,K}\). The denominator
errors \(S_{1,K}^2 S_{2,K}\) and \(S_{1,K}S_{3,K}\) are killed since
\begin{equation*}
\fitmath{.987\linewidth}{4X_0+2W-a_K-t\ge t-A-2e+2\ell>0
                  \quad (a_D=A,\ a_H=B,\ a_F=0).}
\end{equation*}
For \(S_{1,K}S_{4,K}\) and the odd degrees at least five use
\(5X_0+W>t\). The ground degree eight vanishes by \(8X_0>t\).
For degree six,
\begin{equation*}
\fitmath{.987\linewidth}{S_{6,F}=\Tr_H(T_4\bar T_2)+N_H T_3,\qquad
 v S_{6,F}\ge6X_0+W-e>t}
\end{equation*}
by \eqref{calc:121d} and \(2(W-B)\ge W-e\). These estimates hold also on
a product of fields.

For each of the three norm maps the terms of degrees two and
three use the identities
\[
 S_1^2/2-S_2=\Tr(x^2)/2,\qquad
 S_1S_2-S_3=(S_1^3-\Tr(x^3))/3 .
\]
Here the trace and the \(S_i\) refer to the same map.
The positive \(S_1S_2\) comes from expanding \(1/(1+S_1)\)
in the inverse character. The term \(-\beta S_{1,D}^3/3\)
in \eqref{calc:122c} cancels the source trace cube.
The other two trace cubes are killed by
the bounds on \(T_1\) and \(S_{1,F}\). In the ground fourth
coefficient, \(\Tr_H(T_1\bar T_3)\) is killed by
\(4X_0+2W-B>t\), and \(N_H T_2\) is killed by \(vT_2>t/2\).
Consequently, at \(x=x_*\) and for all \(x\) with \(v x\ge Y\),
the expansion of \eqref{calc:121e} gives
\begin{equation}\label{calc:126c}
\fitmath{.86\linewidth}{\frac{\mathcal A(x)}{\Psi(x)}
   =\psi_E(-zx^3/3)\,\psi_H(-d N_{E/H}x).}
\end{equation}
On \(v x\ge Y\) the right side is one, by \(3Y+W>t\) and
\(4Y+B>t\). This argument uses the test only on its ordinary
group, so it includes \(3j\le b\le4j-1\) with the arithmetic
coefficient and offset of \eqref{calc:120b}.

\proofstep{3}{Multiplicative localization}\hypertarget{proofstep:3888898}{} 

On \(v y>Y\) we have \(\mathcal A(y)=\Psi(y)=\psi_E(-Ly)\).
In the actual Tate integral write the unit variable as \(1+x\).
Translation by \(1+y\) multiplies the integrand by
\(\mathcal A(y)\psi_E(zxy)\). These translations select exactly
\(x_*+\{v x\ge Y\}\) by trace duality, as do additive translations
by \(y\) in the formal Gaussian. The conductor normalization here
is the one at \(z\). Indeed the ordinary phase is valid on
\(v y>G\), and \(t-W>G\) because \(X_0>0\). On each component
the raw additive coefficient \(z\) therefore gives precisely the
last nontrivial grade. This also justifies the unit integral when
the algebra is split.

Write the selected coset as \(x=x_*+(1+x_*)y\), \(v y\ge Y\).
The exact multiplicative identity gives
\(\mathcal A(x)/\mathcal A(x_*)=\Psi(y)\psi_E(zx_*y)\).
For \(\Psi(x)/\Psi(x_*)\) the extra exponent is
\((zx_*^2-Ux_*)y+zx_*y^2+zx_*^2y^2/2 .\)
The respective lower bounds for its valuations plus \(W\) are
\((t-A+\ell-2e)/2,\ X_0,\ t-A-2e\), all strictly positive.
Thus the ratio of integrands is constant on this coset. The
change of variable has unit Jacobian, the measures differ there
only by a positive constant, and both normalized factors have
modulus one. We obtain
\begin{equation}\label{calc:126d}
\fitmath{.86\linewidth}{{\displaystyle
 \frac{K_E(\Phi,z)}{G_E(z,U)}
       =\psi_E(-zx_*^3/3)\,\psi_H(-d N_{E/H}x_*) .}}
\end{equation}
\end{proof}

\begin{proposition}[The supplementary phases for every quartic above the midpoint bound]\label{calcs:D2.6}
At every odd minimum Swan conductor \(s>16e\), the two supplementary phases give the full signed common-field ramified quadratic comparison for all cores with \(b\ge4j+1\) and all scalar translates. The conclusion holds for every quartic defining field and removes the additional test-dependent inequality of Lemma~\ref{calcs:D2.4}.
\end{proposition}
\begin{proof}
\proofstep{1}{The quartic tower at unequal first breaks}\hypertarget{proofstep:3890828}{} 

Assume \(s>16e,\ A=w/4>e\), and put \(D_0=s/4,\ B=j/2\), with \(t,d,z,\Phi\) and both arithmetic midpoints as in \eqref{calc:126a}, including odd \(b\ge3j\). Let \(F\subset R\subset D\) be a quadratic tower with breaks \(i,b'\), and suppose \(j\ne i\). We prove both actual supplementary factors \eqref{calc:122h} on the norm \(N_H(\beta+d)\). All valuations are normalized by \(F\).

\proofstep{2}{The two quadratic steps}\hypertarget{proofstep:3891268}{} 

Write \(I=i/2,\ C_0=b'/4,\ M=RH,\ r=j_R/4\), where \(j_R\) is the break of the test character restricted to \(R\). Then
\begin{equation*}
\fitmath{.987\linewidth}{A=I+C_0,\quad I,C_0,B\le e,\qquad
 r=\begin{cases}B/2& B<I,\\ B-I/2& B>I.\end{cases}}
\end{equation*}
Both cases give a totally ramified \(M/F\). Put \(W=A+\ell=a_E\) as in \eqref{calc:121c}. Thus \(2\ell=r\) for \(r<C_0\), \(2\ell=2r-C_0\) for \(r>C_0\), and \(2\ell\le r\) for equality, including a possible split or unramified last step. We use the identity
\begin{equation*}
\fitmath{.987\linewidth}{T_2(y)=e_{2,E/H}(y)
       =\Tr_{M/H}N_{E/M}y+
                             N_{M/H}\Tr_{E/M}y .}
\end{equation*}
The two terms gain above \(2v y\) at least
\begin{equation}\label{calc:127a}
\fitmath{.86\linewidth}{\Gamma_1=I+r-B,\quad \Gamma_2=2(C_0+\ell-r),\qquad
 \Gamma=\min(\Gamma_1,\Gamma_2)\ge\Gamma_0=A-e-B+2\ell.}
\end{equation}
Indeed \(\Gamma_1-\Gamma_0=e-C_0+r-2\ell\ge0\) by the three break cases. Also \(\Gamma_2-\Gamma_0=C_0-I-2r+e+B\) equals \(C_0-I+e\) or \(C_0-B+e\). The gains hold for each field factor and for the total étale norm.

Put
\begin{equation*}
\fitmath{.987\linewidth}{X_0=(t-A-e)/2,\quad Y=(t-W)/2,\quad
 Z=(t-A+e)/2-\ell,\quad R_0=A-e-B/2 .}
\end{equation*}
The formal Gaussian \(\Psi(x)=\psi_E(zx^2/2-Ux)\) is additive on \(v y>Y\). Write its restriction as \(\psi_E(-Ly)\) and put \(x_*=L/z\). The trace increments there are ordinary on the true groups, so this same restriction equals
\begin{equation}\label{calc:127b}
\fitmath{.86\linewidth}{\psi_D(-\beta N_{E/D}y)\,
      \psi_H(-dT_2(y))\,\psi_F(-q N_H T_1(y)),
         \qquad T_1(y)=\Tr_{E/H}y .}
\end{equation}
This follows by the half-trace identities without evaluating any higher-degree norm. Duality gives
\begin{equation}\label{calc:127c}
\fitmath{.86\linewidth}{vx_*\ge X_0+\tfrac12\min(e-2\ell,\Gamma-\Gamma_0,A+e-2B).}
\end{equation}
Indeed at \(v y>Z\) the three phases in \eqref{calc:127b} are killed with the displayed respective margins in their raw conductors, and the thresholds are quadratic in \(v y\). The minimum is at most \(e-2\ell\le2(Z-Y)\), so the same test at \(v y>Z-\tfrac12\min(\cdots)\) is valid. In particular \(v x_*\ge X_0>0\), so \eqref{calc:126b} gives \(v T_2(x_*)>t/2\).

\proofstep{3}{The nontrivial norm range}\hypertarget{proofstep:3893613}{} 

If \(R_0\le0\), the norm is already killed since \(4X_0+B>t\).
The cubic is also killed by \eqref{calc:127c}. Indeed
\(\Gamma-\Gamma_0\ge A-e-2\ell\) because \(2A-2e-B\le0\);
the other two margins are at least \(A-e-2\ell\) as well.
This gives \(3v x_*+W>t\), using \(t>4e\).
The two scalar supplements on the ground presentation are trivial by the comparison at the end below.

Now let \(R_0>0\). Then \(C_0>r\), since for \(B<I\) one has \(C_0>B/2\), and for \(B>I\) one has \(C_0>e+B/2-I\ge B-I/2\). In particular \(E/H\) is a totally ramified quartic and
\begin{equation*}
\fitmath{.987\linewidth}{\ell=r/2\ge B/4,\quad
       \Gamma\ge\Gamma_0\ge R_0,\quad e-2\ell\ge R_0 .}
\end{equation*}
For the last inequality use \(A\le2e\) when \(B<I\) and \(C_0+(I+B)/2\le2e\) otherwise.

Choose \(\varpi\) uniformizing \(M\) and \(\varpi_H=-N_{M/H}\varpi\).
Its quadratic equation gives \(v(\varpi^2/\varpi_H-1)\ge\Gamma_1\).
For \(d=\sum[d_i]\varpi_H^i\) set \(r_d=\sum[\sqrt{d_i}]\varpi^i\).
Since \(0<\Gamma_1\le e\), one has \(v(r_d^2/d-1)\ge\Gamma_1\) and also \(v(N_{M/H}r_d/d-1)\ge\Gamma_1\) by the quadratic trace identity. It follows that
\(v(N_{E/H}r_d/d^2-1)\ge2\Gamma_1 .\)
Crucially, by the two terms of \eqref{calc:127a},
\begin{equation}\label{calc:127d}
\fitmath{.86\linewidth}{v(T_2(r_d y)-dT_2(y))
            \ge 2v y-t+\Gamma+\Gamma_1.}
\end{equation}
The first term acquires \(r_d^2-d\) inside the trace to \(H\), the second acquires \(N_{M/H}r_d-d\).

\emph{A common precision for the two phases.}
We give the substitution once, including the case of equal first
breaks used below. For \(R_0>0\) put
\[
 \rho=\max(R_0,A-e-2\ell).
\]
Suppose \(r_d\) has the same order \(v d/2\) in all components and
\[
\begin{aligned}
 \rho&\le\min(e-2\ell,A+e-2B,A-B),\qquad
                   \Gamma+\rho\ge2R_0,\\
 v(r_d^2-d)&\ge v d+\rho,\qquad
 v(N_{E/H}r_d-d^2)\ge2v d+2R_0,\\
 v(T_2(r_d y)-d T_2(y))&\ge2v y-t+\Gamma_0+\rho .
\end{aligned}
\]
For unequal breaks \(\rho=R_0\) since \(2\ell\ge B/2\).
The inequalities follow from the bounds above, using
\(\Gamma_1\ge\Gamma\ge\Gamma_0\ge R_0\) in \eqref{calc:127d}.

Test \eqref{calc:127b} at \(v y>Z-\rho/2\ge Y\).
The source norm and the last factor are trivial by the first two
upper bounds on \(\rho\). The change from \(dT_2(y)\) to
\(T_2(r_d y)\) has order strictly greater than
\(2Z-t+\Gamma_0=-B\). In the half-square identity for this last
coefficient, the trace square over \(H\) is killed with margin
\(A-B-\rho\ge0\) and the strict cutoff. Thus
\[
 \Psi(y)=\psi_E((r_d y)^2/2)=\psi_E(-d_1r_d y).
\]
Indeed \(vN_{E/D}(r_d y)>-A+e-2\ell-\rho\ge-A\) and
\(v\Tr_{E/D}(r_d y)>(-A+e-\rho)/2\ge-A/2\), so the last
equality follows from \eqref{calc:117f}. Duality gives
\(v(L-d_1r_d)\ge X_0-t+\rho/2\), in particular
\begin{equation}\label{calc:127e}
\fitmath{.86\linewidth}{v(L-d_1r_d)\ge X_0-t+R_0/2 .}
\end{equation}

Write \(a=d_1r_d,\ C=N_Dd_1\). In the expansion of
\(N_{E/H}L-N_{E/H}a\), measure orders above \(4(X_0-t)\).
The gains in degrees one and three in \(L-a\) are at least
\(W-B\ge2R_0\), in degree two at least \(\Gamma+\rho\), and in
degree four at least \(2\rho\). For \(a\ne0\) apply the elementary
coefficient bounds to \((L-a)/a\) and multiply by \(N_{E/H}a\).
This works in a product since \(a\) has equal order in the
components. For \(a=0\) use only the fourth degree.
Hence
\[
 \begin{aligned}
 v(N_{E/H}L-Cd^2)&\ge4(X_0-t)+2R_0,\\
 v(L^3-d_1^3 d\,r_d)&\ge3(X_0-t)+\rho/2 .
 \end{aligned}
\]
The second inequality uses the difference of cubes followed by
\(r_d^2\equiv d\) to relative order \(\rho\).
In \eqref{calc:126d}, after division by \(N_{E/H}z=P_\beta(-d)\)
and \(z^2\), respectively, the errors in the phases have orders
above the raw conductors by at least
\[
 t-4e,\qquad (t-A-3e+2\ell+\rho)/2\ge(t-4e)/2 .
\]
Both are positive. Thus the two phases at the centre are
\[
 \psi_H(-Cd^3/P_\beta(-d)),\qquad
 \psi_E(-d_1^3 d\,r_d/(3z^2)),\qquad P_\beta(X)=N_D(X-\beta).
\]

\proofstep{4}{Agreement with the scalar presentation}\hypertarget{proofstep:3896426}{} 

The norm factor agrees by partial fractions exactly as in \eqref{calc:121b}, also when \(R_0\le0\) since then \(t>2A+2e-B\). For the cubic let \(S\) be the ground sum of \eqref{calc:122i} on the presentation of \(N_H(\beta+d)\). Apply \eqref{calc:125c}, which is purely algebraic. If \(R_0\le0\), the traced term there has order at least \(t-D_0+B>A+3e-D_0\), by expansion into products from \(D,H\) and the gain \(B\). This proves triviality of the ground cubic. Otherwise put \(S'=\Tr_{E/D}(d r_d/z^2)\). The cross term in \(\beta(S')^2\) has order at least \(t-D_0+e\). In replacing \(r_d^2\) by \(d\), expand \(z^{-4}\) geometrically. Each monomial is a product from \(D\) and \(M\), with trace to \(D\) gaining \(r\), the trace gain from \(M\) to \(R\). Hence this error has order at least
\(t-D_0+\Gamma_1+r\ge t-D_0+A-e>A+3e-D_0 ,\)
since \(\Gamma_1+r=I+2r-B\ge I\ge A-e\).
As \(D_0>4e\), the squared comparison of \eqref{calc:125c} gives \(v(S-S')>(A+3e)/2\), hence the two cubic characters agree. This proves the claimed joint comparison at unequal first breaks.

\proofstep{5}{Equal test and first tower breaks}\hypertarget{proofstep:3897565}{} 

We retain the notation of \eqref{calc:127a}--\eqref{calc:127e}, now with \(j=i\), hence \(B=I\) and \(A=B+C_0\). Put \(M=R\otimes_F H\). Let \(r=j_R/4\) be the normalized trace gain from \(M\) to \(R\), with \(r=0\) in the split or unramified case. Thus \(0\le r\le B/2\). The trace gain from \(M\) to \(H\) is also \(r\) by the different formula. Norms and traces of split algebras use both components.

The first part of the proof through \eqref{calc:127c} remains valid. Indeed
\begin{equation*}
\fitmath{.987\linewidth}{\Gamma_1=r,\qquad \Gamma_2=2(C_0+\ell-r),\qquad
  \Gamma_0=C_0-e+2\ell .}
\end{equation*}
As before \(\Gamma_1-\Gamma_0=e-C_0+r-2\ell\ge0\), using \(2\ell=r\) for \(r<C_0\), \(2\ell=2r-C_0\) for \(r>C_0\), and \(2\ell\le r\) for equality. Also \(\Gamma_2-\Gamma_0=C_0+e-2r\ge0\). Thus \eqref{calc:127a} holds, and the midpoint estimate, \eqref{calc:126b}, and multiplicative localization apply without change.

If \(R_0=B/2+C_0-e\le0\), then \(2A+2e-B-t<2R_0\le0\), killing both the actual and scalar-presentation norm terms. In \eqref{calc:127c} each margin is at least \(A-e-2\ell\). For the middle one this is \(\Gamma\ge2R_0\), automatic from \(\Gamma\ge0\). For the last one use \(B\le e\). Thus \(3v x_*+W>t\), killing the actual cubic. On the scalar presentation, \eqref{calc:125c} gives a traced term of order at least \(t-D_0+B>A+3e-D_0\), since \(A\le B+e\). The same strict bound holds for its error \(A-e\) because \(D_0>4e\). This kills the scalar cubic as well.

Suppose now \(R_0>0\). We have \(C_0>e-B/2\ge B/2\ge r\), so
\begin{equation*}
\fitmath{.987\linewidth}{2\ell=r,\qquad \Gamma=r,\qquad
          H_0=A-e-r=B+C_0-e-r\ge R_0>0 .}
\end{equation*}
Here \(H_0\) denotes a precision, in the valuation normalized on \(F\). Choose \(a\in M\) with \(\Tr_{M/R}a=1\) and \(v a\ge-r\), by the quadratic trace ideal. This holds in the unramified case as well, and in a split product one may take \((1,0)\). Set \(d_R=\Tr_{M/R}(ad)\). The nontrivial automorphism over \(R\) acts on \(H\) by its quadratic involution, so
\(v(d-d_R)\ge v d+B-r .\)
Indeed \(d=c+q\) and \(v(c-\bar c)=v c+B\) by oddness of the intrinsic valuation of \(c\). This argument applies componentwise if \(M\) is split.

Choose \(r_d\in D\) with \(v(r_d^2-d_R)\ge v d+C_0\). To construct it use a uniformizer \(\pi\) of \(D\) and \(\pi_R=-N_{D/R}\pi\). The quadratic equation of \(\pi\) gives \(v(\pi^2/\pi_R-1)\ge C_0\). In the expansion \(d_R=\sum_i[d_i]\pi_R^i\) take \(r_d=\sum_i[\sqrt{d_i}]\pi^i\). All doubled cross terms have gain \(e\ge C_0\). The relative trace identity also gives \(v(N_{D/R}r_d-d_R)\ge v d+C_0\). Consequently, writing \(p_*=\min(C_0,B-r)\), we have
\begin{equation}\label{calc:127f}
\fitmath{.86\linewidth}{\begin{aligned}
 v(r_d^2-d),\ v(N_{D/R}r_d-d)&\ge v d+p_*,\\
 v(N_Dr_d-d^2)&\ge2v d+2R_0 .
 \end{aligned}}
\end{equation}
For the last line compare \(N_{R/F}N_{D/R}r_d\) with \(d_R^2\) to relative order \(\min(C_0,B)\) by the quadratic trace bound, and compare \(d_R^2\) with \(d^2\) to relative order \(2(B-r)\). Each precision is at least \(2R_0=B+2C_0-2e\). Here \(v(N_{E/H}r_d-d^2)\) satisfies the identical estimate because \(r_d\) belongs to \(D\).

The replacement for \eqref{calc:127d} is
\begin{equation}\label{calc:127g}
\fitmath{.86\linewidth}{v(T_2(r_d y)-dT_2(y))
     \ge 2v y-t+\min(r+p_*,\,2C_0-r)
     \ge 2v y-t+\Gamma_0+H_0 .}
\end{equation}
In the first tower term use \(N_{E/M}r_d=N_{D/R}r_d\) and \eqref{calc:127f} inside the trace with gain \(r\). In the second, bound both terms separately by the inner trace gain \(\Gamma_2=2C_0-r\). For the last inequality note that \(\Gamma_0+H_0=B+2C_0-2e=2R_0\), which is at most \(B,\ r+C_0,\ 2C_0-r\).

Here the common precision is
\(\rho=A-e-r=H_0\ge R_0\). It is at most each of
\(e-2\ell=e-r,\ A+e-2B,\ A-B=C_0\), since
\(A\le2e,\ B\le e\). Also
\(\Gamma+\rho=r+H_0=A-e\ge2R_0\) and
\(p_*=\min(C_0,B-r)\ge H_0\).
Equations \eqref{calc:127f}--\eqref{calc:127g} thus give all the hypotheses
of the substitution above. In particular
\begin{equation}\label{calc:127h}
\fitmath{.86\linewidth}{v(L-d_1r_d)\ge X_0-t+H_0/2 .}
\end{equation}
It gives exactly the same fourth norm phase, including for split
\(M\). The cubic phase is \(\psi_E(-d_1^3d\,r_d/(3z^2))\).
Its exponent is a convergent sum of products from \(D\) and \(H\), of orders at least \(t/2-3(A+e)/2\). Trace to \(D\) gains \(B\) by the geometric expansion of \(z^{-2}\). The resulting raw margin is
\((t-A-3e+2B)/2>0\)
because \(t>4e,\ A=B+C_0\le B+e\). Thus the actual cubic is trivial. The scalar-presentation cubic is also one by the \eqref{calc:125c} argument above, which used only \(A\le B+e\). This proves both supplementary factors in the equal-break case.

\proofstep{6}{Primitive quartic fields}\hypertarget{proofstep:3903390}{} 

In the absence of a quadratic intermediate field take the tame
cubic \(K/F\) that makes \(DK/K\) a quadratic tower. Indeed the
transitive quartic group without an invariant pairing is \(A_4\)
or \(S_4\); the stabilizer of one pairing has index three and
contains the transitive normal Klein four. Each component of \(E\)
has degree a power of two and residue degree dividing two. After
extension to \(K\) the component is still a field, tame over the
old one. The normalized trace gains \(A,B,W\) are unchanged in
the valuation extending \(v_F\), by transitivity of differents.

Only the two additive phases of \eqref{calc:126d} have to be compared.
Use the raw additive character over \(K\). Since the extension
is tame it again has conductor the maximal ideal. The original
\(L,d_1\) are still valid over \(K\). For \(v y>Y\)
over the extended algebra, apply the defining equation for \(L\)
to the trace back to \(E\). In passing from the square of the
trace to the trace of the square, the error after division by two
is the second elementary coefficient, of order \(>2Y=t-W\);
the multiplier \(z\) therefore gives trivial phase. The same
argument at order \(>-A/2\) gives the assertion for \(d_1\).
Likewise the three ordinary offset identities used in \eqref{calc:127b}
extend at their true strict half grades. The ground presentation
and \eqref{calc:125c} remain available with their original \(S\), since the
congruence itself persists under scalar extension. All estimates
in the tower calculation are homogeneous in these normalized orders.
Thus the tower result compares the cubes of the two additive
expressions. Their values are roots of unity of two-power order,
so the comparison descends. No compact base change or restriction
of a sign through a quadratic extension occurs.

\proofstep{7}{Cancellation of the norm supplement}\hypertarget{proofstep:3905115}{} 

Let \(\delta_D\) here denote only the supplementary character
\eqref{calc:122h}, with trivial ground value. Combining both calculations
with \eqref{calc:126d} gives
\begin{equation}\label{calc:127i}
\fitmath{.86\linewidth}{K_E(\Phi,z)=G_E(z,U)\,\delta_D(N_{E/D}z)
         \qquad(s>16e,\ w>4e,\ b\ge3j).}
\end{equation}
This uses the arithmetic test field. In particular for
\(b\ge4j+1\), the assigned source correction in \eqref{calc:108b} has just
this supplementary value. Cancelling it leaves the formal sign
\eqref{calc:109i} as in Lemma~\ref{calcs:D2.4}, without the extra inequality on \(t\).
For \(w\le4e\) use \eqref{calc:112a} directly. Lower scalar twists are covered
by \eqref{calc:124c}--\eqref{calc:124d}, and the upper scalar reference is still the one after
\eqref{calc:115f}. Thus all common-field ramified quadratic comparisons with
\(b\ge4j+1\) hold for every odd minimum \(s>16e\).
\end{proof}

\begin{proposition}[All signed tests above sixteen times the ramification index]\label{calcs:D2.7}
For every finite \(F/\mathbf Q_2\), the local construction and
its inverse give a bijection between rank-four supercuspidals
and irreducible rank-four Weil representations of odd minimum
Swan conductor \(s>16e\). The minimum is taken on the scalar
orbit. The bijection respects scalar twists and preserves
determinants and all signed rank-one and rank-two local factors.
\end{proposition}
\begin{proof}
Let \(s>16e\) be odd and use the matched source pair of Proposition~\ref{calcs:D2.3}.
After moving any scalar of height below the quartic depth to the
source, use the displaced coefficient of \eqref{calc:124c}--\eqref{calc:124d}
when \(w>4e\), and \eqref{calc:112a} otherwise.
In this section return to the notation of \eqref{calc:105b}--\eqref{calc:105e}:
\(z=\beta+q,\ k=-vz=\max(s/4,h)>4e\), and the joint coefficient
is \(z+c\). For a smaller ramified quadratic core
\(3j\le b\le4j-1\) we have
\(k>2j>b/2 .\)
We first prove the arithmetic endpoint identity
\begin{equation}\label{calc:128a}
\fitmath{.86\linewidth}{\frac{\lambda_{E/F}K_E(\Phi,z+c)}{C_\chi}
        =\mu_D(z^2 U_A)\,\kappa(N_Dz)\,\kappa(\ell_A)\,R_{x_A}.}
\end{equation}
No compact label is assigned to the arithmetic quadratic field.

The finite sum \eqref{calc:105g} and its formal Gaussian ratio \eqref{calc:120b} need
only \(k>2j\): indeed \(I=\min(\lceil(b-j)/2\rceil,\lceil k\rceil-j)\)
has \(3I>b-j,\ 2I\ge\lfloor(b-j)/2\rfloor+1\).
Indeed \(I\ge j\), \(b-j\le3j-1\), and the scalar height
is at most \(\max(0,b-\lceil k\rceil)<2j\).
The polar dual grade \(b-j+1-I\) is at least
\(b+1-\lceil k\rceil\), strictly above this height when it
is positive. Thus the ordinary and polar bounds in \eqref{calc:105g}
are unchanged. Take the resulting
offset \(u_H\), ordinary on the true midpoint. For \(w>4e\)
equation \eqref{calc:127i} gives exactly the formal joint Gaussian times
the supplementary character at \(z^2 U_A\). For \(w\le4e\)
the Gaussian alone suffices: the calculation of \eqref{calc:108d}--\eqref{calc:108e}
after \eqref{calc:112g} uses \(k>w,\ k>2j\). Its residual trace to \(H\)
has intrinsic grade at least \(\lceil k\rceil-j\ge I\), and
every higher increment there has intrinsic grade \(>k>b/2\).
The test refinement on \(I\) thus suffices for that calculation.

Take the source presentation at \(z^2 U_A\), and on the
test take
\(N_{E/H}(z+c)=(N_Dz)\ell_A(1+x_A/c).\)
Its formal correction is \(\kappa(N_Dz)\kappa(\ell_A)R_{x_A}\),
since the two copies at \(c+x_A,c\) have quotient \eqref{calc:120b}.
The identity \eqref{calc:108f}--\eqref{calc:109i} applies on this formal list. Indeed the
square scaling following \eqref{calc:109i} transports all offsets satisfying
\eqref{calc:32}, changes the ground constants only by squares, and preserves
the Gaussian integrals. The upper reference has exponent eight as
there. Multiplication by the supplementary character when \(w>4e\)
restores exactly \(\mu_D\) by \eqref{calc:122h}, proving \eqref{calc:128a}.

This is \eqref{calc:105h}. The determinant and scalar estimates \eqref{calc:105j} concern
only the rank-two pair. The source quotient used in \eqref{calc:105k} has
increment of order \(\ge k-j>k/2\), where the compact law at \(z\)
is ordinary by \eqref{calc:105b} and \eqref{calc:122k}. Hence the calculation \eqref{calc:105k}--\eqref{calc:105l}
applies verbatim to the two quadratic fields. In particular
it uses \(k-2j>0\) for the nonlinear errors and includes \(b=3j\).
This proves all the smaller ramified inducing cases.

\proofstep{1}{Primitive quadratic tests}\hypertarget{proofstep:3909329}{} 

By Lemma~\ref{calcs:D1.69} one may assume the primitive core has Swan \(b_0\)
with \(3b_0>s\). We use the cubic \(K/F\) of Proposition~\ref{calcs:D1.52}, \(r=e(K/F)\).
The arithmetic test restricts to an induced test with
\(b'=rb_0=3j\), \(j\) odd. Set \(D'=DK,\ e'=re,\ s'=rs,\ w'=rw\).
The original source remains induced from \(D'\), with line
\(\theta'=\theta\circ N_{D'/D}\), by linear disjointness and
Mackey. We have \(k'=rk>4e'\ge2j\).

We use \eqref{calc:128a} over \(K\) on the arithmetic source with its own
scalar prescription. The coefficient \(\beta\) still works.
When \(w>4e\) the true midpoint has normalized order
\(>(s/4-A)/2\) in the original valuation. On this group the tame
trace reaches the original midpoint and the higher terms of the
norm have order \(>s/4-A\), killed by the line. At \(w\le4e\)
use order \(>s/8\) in the same argument for \eqref{calc:112a}.
The scalar \(\chi_K\) likewise has coefficient \(q\), since on
order \(>h/2\) its nonlinear terms are killed. Let \(\Gamma'\)
be the compact field label given by this new scalar prescription,
twisted by \(\chi_K\circ N_{D'/K}\). It is ordinary at \(z\) on
order \(>k'/2\) in the valuation normalized on \(K\).

In this calculation \(H/K\) denotes the inducing field of
\(T_{0,K}\). Write \(\nu'\) for the twisted arithmetic line and
\(\mu'=\nu'/\Gamma'\). The square of the matched standard root
over \(K\) is \(C_\chi\psi_{D'}(z)^2/\Gamma'(z)^2\), with all
scalar terms now taken over \(K\). In \eqref{calc:105e} and
\eqref{calc:128a} the cancellation uses
\[
 \begin{aligned}
 \frac{\psi_{D'\otimes_K H}(z+c_A)}{\psi_{D'}(z)^2}
       &=\psi_K(4p_A),\\
 \frac{\mu'(z^2 U_A)\Gamma'(z)^2}{\nu'(z^2 U_A)}
       &=\Gamma'(U_A)^{-1},\\
 \frac{\kappa(N_{D'/K}z)}{\xi(N_{D'/K}z)}
       &=(\det T_{0,K})(N_{D'/K}z)^{-1}.
 \end{aligned}
\]
The last equality uses \(\kappa^2=1\). The same identity puts
\(\kappa(\ell_A)\) in the denominator.
The arithmetic relative root is
\begin{equation}\label{calc:128b}
\fitmath{.86\linewidth}{\frac{\psi_K(4p_A)}
 {\Gamma'(U_A)\,(\det T_{0,K})(N_{D'/K}z)\,E_A},
 \qquad E_A=\xi(Z(c_A))\kappa(\ell_A)/R_{x_A}.}
\end{equation}
Here \(Z(X)=N_{D'/K}(1+X/z)\) has the original ground coefficients,
and \(N_{D'/K}z=N_{D/F}z\). Compare with the cube of \eqref{calc:103d},
using the original compact test, with \(p_N,n_N,c_N\) now
viewed over \(K\). Both \(U_i-1\) have order at least
\(\min(k'-j,2k'-3j)=k'-j>k'/2\) by \eqref{calc:104b}. Thus
\(\Gamma'(U_N)=\Gamma(U_N)^3\) by the ordinary laws and trace
transitivity. The determinant at the ground argument is its original
cube. This does not require any identification between correcting
characters over the two fields.

By \eqref{calc:104b} we have exactly \eqref{calc:105j} for the data over \(K\):
the relative norm precision is \(>3j/4\). The heights of both
scalar arguments are \(<j\), so \(R_{x_A}=R_{x_N}=1\) by \eqref{calc:105g}
with \(I=j\). Also \(\ell_i-1\) have order \(>j\): in the reduction
in \eqref{calc:105k} every nonconstant contribution to \(\ell_i\) contains
\(P_i\) or \(N_i\), both of order \(>j\). Thus \eqref{calc:104c} is exactly
\eqref{calc:105l} with the cubed compact endpoint. Its tame scalar induction
uses a scalar of restricted height \(<j\), strictly below the
restricted test slope \(3j/2\). The differential in \eqref{calc:105k}--\eqref{calc:105l}
now proves that \eqref{calc:128b} is the cube of \eqref{calc:103d}.

Finally the tame induction argument following \eqref{calc:104c} applies since
\(k>b_0/2\). It identifies \eqref{calc:128b} with the cube of the ground
arithmetic relative root. Normalize the determinant to two-power
order as there. The two relative roots have two-power order, so
cubing is injective. The matched standard references restore the
full signed factors. This covers primitive tests and their scalar
translates without assuming a compact base change.

\proofstep{2}{Full signed correspondence above \(16e\)}\hypertarget{proofstep:3912814}{} 

Proposition~\ref{calcs:D2.3} gives the bijection and the
comparisons for determinants, scalar tests and unramified quadratic
inductions. For a ramified induction choose a least-break
presentation as after \eqref{calc:103g}. Then \(b\ge3j\).
Use \eqref{calc:127i} and its consequence if \(b\ge4j+1\), and
\eqref{calc:128a} otherwise. The preceding step covers primitive
tests. The conductor and Euler terms and multiplicativity follow
as in the proof of Proposition~\ref{calcs:D1.64}. Smaller odd
minima, even minima and general Weil--Deligne parameters require
separate arguments.
\end{proof}

\subsection{The projective break and the inverse}

\begin{proposition}[The projective break of primitive parameters of rank two or four]\label{calcs:D2.8}
Let \(Y\) be primitive of dimension \(n=2\) or \(4\), with odd Swan
conductor \(s\), over a finite extension \(F/\mathbf Q_2\) of absolute
ramification index \(e\). Write \(K\) for its projective kernel
field, \(T\) for the maximal tame subfield and \(t=e(T/F)\).
The extension \(K/T\) has a single positive break \(j\), which
is odd and satisfies
\begin{equation}\label{calc:129a}
\fitmath{.86\linewidth}{ts=(n+1)j,\qquad
 j<2te,\qquad t\mid n+1,\qquad (t,j)=1.}
\end{equation}
In particular primitive quartics have \(s\le10e-1\), and primitive quadratics have \(s\le6e-1\).
\end{proposition}
\begin{proof}
The restriction to wild inertia is irreducible. Indeed the unramified induction conductor formula and odd Swan give irreducibility on inertia, since the unramified orbit length divides both \(n\) and \(s\). The tame inertia orbit of a wild constituent has odd length dividing \(n\). Its multiplicity is one because a finite cyclic group has only one-dimensional irreducible projective representations. A power of Frobenius acts trivially by conjugation on the finite
inertia image, hence is scalar by Schur's lemma. The projective
image is therefore finite. Put \(V=\Gal(K/T)\) and \(A=Z(V)[2]\), the subgroup of central elements killed by two. The finite projective wild two-group \(V\) is nontrivial by wild irreducibility. The scalar commutators on \(A\) define an alternating binary pairing. Its radical is characteristic under the Weil action. The inverse image of a nonzero radical in the finite wild image would be a commuting normal family of finite-order matrices containing a nonscalar element. Its distinct joint weight spaces give an imprimitivity decomposition. Thus the pairing is perfect. Every element of \(V\) commutes projectively with \(A\), and after multiplying by a lift from \(A\) can be made to commute linearly with all its lifts. The subgroup of \(V\) admitting such commuting lifts is normal and meets \(A\) trivially. Every nontrivial normal subgroup of a finite two-group meets the centre in an involution, so this subgroup is trivial. Hence \(V=A\). The linear span of the lifts is the full matrix algebra by wild irreducibility, and they are linearly independent by their distinct commutation characters. Therefore \(|V|=n^2\). Its projective centralizer is \(V\).
Indeed a matrix centralizing \(V\) projectively gives a character
of \(V\) by commutation, and the pairing realizes this character
by an element of \(V\). What remains commutes linearly with all
the lifts. These span the full matrix algebra since the \(n^2\)
lifts have distinct characters under conjugation by \(V\).
In particular \(\Gamma=\Gal(T/F)\) acts faithfully
on \(V\).

There is no nonzero \(\Gamma\)-stable totally isotropic subspace.
Its inverse image would act by commuting semisimple matrices, with
more than one simultaneous weight because the subspace contains
a nonscalar projective element. The whole Weil group permutes
the weight spaces, contradicting primitivity. Taking the radical
of any stable subspace now shows that it is nondegenerate.

\proofstep{1}{The possible ramification filtrations}\hypertarget{proofstep:3917339}{} 

All upper ramification subgroups of \(V\) are stable. Thus in
dimension two over \(\mathbf F_2\) there is only one jump. In
dimension four there could initially be two jumps \(j<k\), with
a nondegenerate plane \(V_2\) surviving above \(j\). Write
\(V=V_1\perp V_2\). Each jump is the break of some quadratic
character of \(T\). These breaks are odd and strictly below
\(2e_T=2te\). Indeed at a positive even grade below \(2e_T\) the
leading digits of squares cover the grade. At \(2e_T\) they have
codimension one by the map \(a\mapsto a^2+\overline{2/\pi_T^{e_T}}a\),
and above this grade all units are squares. The last nontrivial
projective subgroup has dimension at least two, so its dual cannot
inject into the one-dimensional top quadratic quotient.

Choose a Lagrangian \(L\) of \(V\), taking one line from each of the
two planes in the two-break case. Write \(M=K^L\). The weights for
the lifts of \(L\) are permuted transitively by \(V/L\), by the
perfect pairing. They are lines and give
\begin{equation*}
\fitmath{.987\linewidth}{Y|_{W_T}=\Ind_{M/T}\chi,\qquad
       m=\Sw_M\chi=ts-w_{M/T},}
\end{equation*}
where \(w_{M/T}\) is the Swan of the permutation representation.
Here \(K/T\) and \(M/T\) are totally ramified. For a nonidentity
\(\sigma\in V/L\), the quotient \(\chi^\sigma/\chi\) is precisely
the quadratic character of \(W_M\) obtained from
\(W_M\to L\) by pairing with \(\sigma\). In particular \(\chi\)
is wild. For the lower break \(a_\sigma\) of \(\sigma\) in \(M/T\)
and \(c_\sigma=\Sw_M(\chi^\sigma/\chi)>0\) one has
\begin{equation}\label{calc:129b}
\fitmath{.86\linewidth}{m\ge a_\sigma+c_\sigma,\qquad
      m=a_\sigma+c_\sigma\quad\text{if }m-a_\sigma\text{ is odd}.}
\end{equation}
For the first assertion use
\(\sigma(1+y)/(1+y)\in U_M^{l+a_\sigma}\) on \(v_My\ge l\ge1\).
For the second take \(l=m-a_\sigma>0\). On this odd grade the
map to grade \(m\) is surjective. In fact for a uniformizer \(\pi\)
and a ground residue lift \(u\), the leading coefficient at \(m\)
of \(\sigma(1+u\pi^l)/(1+u\pi^l)-1\) is \(\bar u\) times \(l\)
times the nonzero leading coefficient of \(\sigma(\pi)/\pi-1\).
Thus the quotient is nontrivial on grade \(l\).

If there were two breaks, the upper jumps of \(M/T\) would be
\(j,k\) and its lower jumps \(j,2k-j\). Those of \(K/T\) in lower
numbering are \(j,4k-3j\). Intersecting with \(L\) and converting
to upper numbering gives \(j,2k-j\) for \(K/M\), with the higher
line \(L\cap V_2\). Here \(w_{M/T}=j+2k\) is odd, hence \(m\) is
even. For the nonzero coset from \(V_1\) one has
\(a_\sigma=c_\sigma=j\), as the pairing kills \(L\cap V_2\).
For that from \(V_2\) one has \(a_\sigma=c_\sigma=2k-j\).
Both lower breaks are odd, so \eqref{calc:129b} forces \(m=2j=2(2k-j)\),
a contradiction.

In the one-break case \(M/T\) and \(K/M\) both have break \(j\).
Then \(w_{M/T}=(n-1)j\) is odd, \(m\) is even, and \eqref{calc:129b} gives
\(m=2j\). This proves \(ts=(n+1)j\).

\proofstep{2}{Tame indices and the top possible Swan}\hypertarget{proofstep:3920374}{} 

The lower filtration of \(K/F\) has the same unique positive jump
\(j\), by compatibility with subgroups. On this grade the additive
residue embedding of \(V\), obtained from the first nonzero digit
of \(\sigma(\pi_K)/\pi_K-1\), carries tame conjugation to multiplication
by the \(j\)-th power of the tame uniformizer character. This follows
by substituting the linear term of the conjugating automorphism
in the uniformizer expansion. That character has order \(t\).
Faithfulness of the action on \(V\) gives \((t,j)=1\), hence
\(t\mid n+1\). This proves \eqref{calc:129a}.

For a quartic, \(t=3\) is therefore impossible. At \(t=1\), the
cyclic Frobenius action must be irreducible. Otherwise there would
be a stable orthogonal decomposition into two planes. Each plane
is irreducible, with the generator of order three, and the two
actions are isomorphic. Every isomorphism of binary symplectic
planes preserves the pairing, so its graph would be an invariant
totally isotropic plane. An irreducible cyclic symplectic action
on four binary dimensions has order five. Indeed its eigenvalue
has order five or fifteen in \(\mathbf F_{16}^\times\), and
self-duality excludes fifteen since none of \(1,2,4,8\) is
\(-1\bmod15\). At \(t=5\) the tame action alone is irreducible
since two has order four modulo five. The corresponding rank-two
alternatives are \(t=1\) with Frobenius of order three or \(t=3\)
with irreducible tame inertia.

In particular \(s=10e-1\) in the quartic case forces \(t=5\),
\(j=2e_T-1=10e-1\), and the projective break over \(F\) is
\(s/5\). Over \(M\) the inducing line has Swan \(2s\), and the
scalar character over \(K\) has Swan \(5s\), by
\(\psi_{K/T}(5s/4)=s+16(s/4)\). At \(t=1\) one has
\(s=5j\le10e-5\). The construction below realizes the quartic
bound at \(e=1\).
These bounds concern primitive representations. For a quartic
induced from a primitive quadratic over a ramified quadratic field
of break \(i\), the separate bound remains \(s\le12e-1+2i\).

Consequently for odd \(10e<s<16e\) a quartic not induced from a
quartic character must be induced from a primitive quadratic over
a ramified quadratic of break \(i\) with
\begin{equation*}
\fitmath{.86\linewidth}{2i\ge s-12e+1,\qquad 1\le i\le2e .}
\end{equation*}
Indeed use the induction formula near the start of the calculations
and \eqref{calc:129a} over that quadratic field. In particular if
\(16e-2<s<16e\), the first break is \(2e\) and the quadratic block
has Swan \(12e-1\). This last assertion is a necessary condition.

\proofstep{3}{Attainment at Swan nine}

Here is a construction over the unramified quartic \(F/\mathbf Q_2\).
Let \(k=\mathbf F_{16}\), let \(\zeta\in k^\times\) have order five
and set \(T=F(\pi)\), \(\pi^5=2\). A generator of \(G=\Gal(T/F)\)
takes \(\pi\) to \([\zeta]\pi\), where brackets denote Teichm\"uller
lifts. Use \(\psi_T=\psi_F\circ\Tr_{T/F}\), with
\(\psi_F([a])=(-1)^{\tr(a)}\) and \(\psi_F|_{\pp_F}=1\),
where \(\tr=\Tr_{k/\mathbf F_2}\). In particular
\(\psi_T([a]/\pi)=1\).

\emph{The invariant pairing.}
Let \(G\) act on \(k\) by multiplication by \(\zeta\). Put
\[
 \omega=\sum_{i=0}^4\zeta^i\wedge\zeta^{i+1}
        \in\bigwedge\nolimits^2_{\mathbf F_2} k,\qquad
 d=\zeta+\zeta^4 .
\]
Consider the alternating binary maps with values in \(k\)
\[
 A(x,b)=x b^4+x^4 b,\quad C(x,b)=x\sqrt b+b\sqrt x,\quad
 P(x,b)=A(x,b)^2+d A(x,b).
\]
They send \(\omega\) to \(d,0,0\), respectively. Indeed \(A\)
is invariant and the five terms for \(C\) sum to zero by the
geometric series with ratio \(\zeta^9\).
As a pairing on \(k^\vee\), \(\omega\) is nonzero and invariant,
hence nondegenerate by irreducibility. Write it in a symplectic basis
as \(x_1\wedge b_1+x_2\wedge b_2\). In particular
\[
 C(x_1,b_1)+C(x_2,b_2)=P(x_1,b_1)+P(x_2,b_2)=0 .
\]

\emph{The quadratic characters.}
For \(x\in k\) prescribe \(\eta_x\) on \(U_T^7/U_T^{10}\) by
\[
 \eta_x\left(1+\sum_{i=7}^9[a_i]\pi^i\right)
    =(-1)^{\tr(d^2 x^8 a_7+x^2 a_8+x a_9)} .
\]
The digits add on this quotient. Squares in it have digits
\((0,u^2,u)\), by squaring \(1+[u]\pi^4\), so the rule kills
all squares. It is \(G\)-equivariant since the three weights on
the dual are \(\zeta^{-7},\zeta^{-8},\zeta^{-9}\).
Extend linearly to quadratic characters of \(T^\times\), then
average the extension over \(G\) in characteristic two. This
keeps the prescription. All nonzero \(\eta_x\) have break nine,
and all kill \(-\pi\), since evaluation on its invariant square
class is a \(G\)-fixed functional on \(k\).
Their joint field \(K\) is totally ramified over \(T\), with
group \(V=k^\vee\) and single break nine.

\emph{A line for each pair.}
For \((x,b)=(x_i,b_i)\) let \(M_x/T\) correspond to \(\eta_x\),
and write a bar for its involution. Choose a uniformizer \(\alpha\)
with norm \(-\pi\) by local reciprocity. Its trace has order five
in \(T\), since the different exponent is ten and
\(v_{M_x}(2\alpha)=11\). Write
\[
 \alpha^2=\pi^5 h\alpha+\pi,\qquad
 h\equiv[h_0]+[h_1]\pi\pmod{\pp_T^2}.
\]
For \(l=9,7\) the value of \(\eta_b\) on \(N_{M_x/T}(1+[a]\alpha^l)\)
is \((-1)^{\tr(aD_l(b))}\), where
\[
 D_9(b)=b h_0+\sqrt b,\qquad
 D_7(b)=b h_1+b^2 h_0+d b^4 .
\]
Indeed the norm increment is
\([a]l\pi^{5+(l-1)/2}h-[a]^2\pi^l\) modulo \(\pp_T^{10}\),
by the quadratic recurrence. Both \(D_l(x)\) vanish, so
\(h_0=1/\sqrt x,\ h_1=\sqrt x+d x^3\). Consequently
\[
 D_9(b)=h_0^2 C(x,b),\qquad D_7(b)=C(x,b)+h_0^2 P(x,b).
\]

We claim there is a character \(\chi_x\) of \(M_x^\times\) of
finite two-power order satisfying
\[
 \begin{aligned}
 \chi_x(\bar y/y)&=\eta_b(N_{M_x/T} y),\\
 \chi_x(1+u)&=\psi_{M_x}(D_x u)\quad(v_{M_x}u\ge16),\\
 D_x&=[C(x,b)]\alpha^{-27}+[P(x,b)]\alpha^{-25}.
 \end{aligned}
\]
The first prescription is well defined since its right hand side
kills \(T^\times\) as a function of \(y\). The second kills \(U_{M_x}^{19}\)
by the raw conductor. To check the intersection, write \(y\)
in the basis \(1,\alpha\). Since \(v_{M_x}(\bar\alpha-\alpha)=10\),
the condition \(\bar y/y\in U_{M_x}^{16}\) is equivalent to
\(y\in T^\times U_{M_x}^7\). Both rules are trivial for
\(y\in U_{M_x}^{10}\), by the trace and norm bounds.
Modulo \(T^\times U_{M_x}^{10}\) it suffices to use
\(y=1+[a]\alpha^l\) with \(l=7,9\), since grade eight is supplied
by \(T^\times\). Then
\(\bar y/y-1\equiv[a](\bar\alpha^l-\alpha^l)\pmod{\pp_{M_x}^{19}}\).
For \(m=25,27\) one has
\[
 \Tr_{M_x/T}\big(\alpha^{-m}(\bar\alpha^l-\alpha^l)\big)
 \equiv -\pi^{9+(l-m)/2}(h^2+\pi)\pmod{\pp_T}.
\]
Indeed \((\alpha-\bar\alpha)^2=\pi^{10}(h^2+\pi)\), and for
positive odd \(r\) the quotient
\((\alpha^r-\bar\alpha^r)/(\alpha-\bar\alpha)\)
is \(\pi^{(r-1)/2}\) to relative order at least nine by the
same recurrence. The term of order \(-1\) with a lifted residue
coefficient is killed by \(\psi_T\). The remaining digits give
exactly \(D_9(b)\) and \(D_7(b)\). This proves compatibility.
Extend on the finite unit quotient and choose a value of two-power
order on a uniformizer.

\emph{The conductor and descent.}
Put \(M=M_{x_1}M_{x_2}\) and
\(\chi=\prod_i(\chi_{x_i}\circ N_{M/M_{x_i}})\).
The two uniformizers satisfy
\(v_M(\alpha_1/\alpha_2-1)\ge9\), since each \(\alpha_i^2/\pi\)
agrees with one to grade eighteen and \(v_M(2)=20\).
The two cancellations on \(\omega\) therefore give
\[
 v_M(D_{x_1}+D_{x_2})\ge-54+9=-45 .
\]
For \(u\in\pp_M^{23}\) the traces to \(M_{x_i}\) have grade at
least sixteen, and the quadratic norms have grade at least
twenty-three. Hence
\[
 \chi(1+u)=\psi_M((D_{x_1}+D_{x_2})u)=1
\]
since \(w_{M/T}=27\). Thus \(\Sw_M\chi\le22\).

Since the two quadratic fields are linearly disjoint,
Mackey's formula and the tensor identity give
\[
 Q=\Ind_{M/T}\chi
    =\bigotimes_{i=1}^2\Ind_{M_{x_i}/T}\chi_{x_i}.
\]
In each factor the two diagonal characters have quotient
\(\eta_{b_i}|_{W_{M_{x_i}}}\), and the other coset exchanges them.
Its projective kernel is therefore
\(\ker\eta_{x_i}\cap\ker\eta_{b_i}\), with the characters viewed
on \(W_T\). A nonscalar diagonal lift anticommutes with an
exchanging lift, giving commutator \(x_i\wedge b_i\).
It follows that
\(Q\) has projective kernel field \(K\) and pairing \(\omega\).
The sixteen lifts span the matrix algebra by nondegeneracy, so
\(Q\) is irreducible. Its Swan conductor is at most \(27+22=49\)
by induction.

The conjugates of \(Q\) differ from it by characters of \(W_T\).
Indeed the pairing determines the projective representation here.
Rescale lifts of a symplectic basis to square to one. The commutation
relations determine the products of the sixteen ordered monomials,
so identifying them gives an automorphism of the matrix algebra,
which is inner. Write \(gQ\simeq Q\otimes\nu_g\) for \(g\in G\).
These characters have two-power order because the induced matrices
in both representations have two-power order. They are trivial
above break \(49/4\) since both representations are.
Modulo self-twists, \(\nu_{gh}=\nu_g\,g\nu_h\). Thus with
\(\lambda=(\prod_{g\in G}\nu_g)^{1/5}\), taking the unique fifth
root of two-power order, \(Q\otimes\lambda\) is invariant.
Indeed \(\nu_g\,g\lambda=\lambda\) modulo self-twists, which have
exponent dividing four by determinants.

The invariant representation extends to \(W_F\) since \(G\) is
cyclic, by rescaling a single intertwiner. Call the extension \(Y\).
The three nontrivial conjugate quotients of the inducing line over
\(M\) are the two restrictions \(\eta_{b_i}|_{W_M}\) and their product.
Indeed each of the two coordinate involutions changes just one of the
two norm pullbacks. The twist leaves these quotients unchanged.
They have break nine by the subgroup filtration of \(K/M\). The inequality in
\eqref{calc:129b} therefore gives Swan at least eighteen for this
line, while the upper bound for the twisted representation stays
at forty-nine. Hence
\[
 45\le5\Sw_F Y\le49 .
\]
Integrality gives \(\Sw_F Y=9\). Finally \(V\) would act transitively
on any imprimitivity decomposition by irreducibility over \(W_T\).
Its kernel on the blocks would be a \(G\)-stable subgroup of index
two or four in \(V\), impossible by irreducibility of the action
of \(G\). Thus \(Y\) is primitive.
\end{proof}

\begin{proposition}[Scalar correction for induction from a quadratic block]\label{calcs:D2.9}\label{calc:130}
Let \(D/P/F\) be a totally ramified quadratic tower with respective breaks \(l,j\), and suppose \(s>6j\) is odd and \(l\ge2j\). Enhanced labels ordinary at the relative midpoint admit a correction giving a quartic compact--Weil pair with matching determinant, scalar factors, and unramified quadratic induction tests. The rank-two block may be primitive; its compact field need not induce its Weil representation.
\end{proposition}
\begin{proof}
Write \(v_D,v_P,v_F\) for the intrinsic valuations and use
raw trace characters, with \(\psi_F\) trivial on \(\pp_F\) and
nontrivial on \(\OO_F\). For the given odd \(s\) we have
\begin{equation}\label{calc:130a}
\fitmath{.86\linewidth}{s>6j,\qquad l\ge2j,\qquad v_D\beta=-s,
       \qquad w=2j+l,\quad m=(s+1)/2-j,\quad R=m-j.}
\end{equation}
The two raw trace characters kill arguments of grade \(>-w\)
and \(>-j\), respectively. Put \(p=\Tr_{D/P}\beta\),
\(A=N_{D/P}\beta\), \(P_\beta(X)=N_{D/F}(X-\beta)\), and
\(\kappa=\omega_{P/F}\). Then \(v_P A=-s,\ v_Dp\ge-s+l\).
We work with enhanced labels \(\Lambda\) satisfying
\(\Lambda(1+x)=\psi_D(\beta x)\) for \(v_D x\ge m\).
This is the relative rank-two ordinary grade and implies the
quartic ordinary condition. No hypothesis on the relative trace
or on the restriction of the label to \(P^\times\) is imposed.

Take another such label \(\Lambda'\), with the same values on
\(P^\times\) and \(\beta\). For the rank-two type over \(P\)
use the normalized coefficient \(\pi_P^j\beta\) and the field
label \(\Lambda'\) times the unramified character taking value
\(\kappa(-1)\) on a uniformizer. Denote by \(V'\) its genuine
local rank-two Weil representation. Our aim is to compare
\(\Ind_{P/F} V'\) with the compact quartic at
\((\beta,\Lambda)\).

\proofstep{1}{The displaced scalar coefficient over \(P\)}\hypertarget{proofstep:3924946}{} 

Choose \(d\in P\) representing
\(\psi_P(dy)=\psi_F(N_{P/F}y)\qquad(v_P y>-j/2).\)
This phase is additive by the trace of the polar product. It is
trivial for \(v_P y>0\), so \(v_P d\ge-j\). Put \(D_0=-N_{P/F}d\).
For a ground coefficient \(c\) of height \(h=-v_Fc>j\), choose
\(r_c\in P\) with \(r_c^2/c,\ N_{P/F}r_c/c\in 1+\pp_P^j\).
Indeed use the Teichm\"uller expansion in the negative norm of a
uniformizer of \(P\) as in \eqref{calc:127d}. Put \(\Delta=d r_c\). Then
\begin{equation}\label{calc:130b}
\fitmath{.86\linewidth}{\begin{aligned}
 \psi_P(\Delta y)&=\psi_F(cN_{P/F}y) \quad(v_P y>h-j/2),\\
 v_P\Delta&\ge-h-j,\qquad
 v_P(\Delta^2-D_0c)\ge-2h-j .
 \end{aligned}}
\end{equation}
The first equality uses \(v_F(Nr_c-c)\ge-h+j/2\). For the
second line use \(d^2-D_0=d\,\Tr_{P/F}d\).
Consequently \(c'=c+\Delta\) is a true ordinary coefficient
for \(\chi_P=\chi\circ N_{P/F}\) if \(\chi\) is ordinary at
\(c\) on \(v_F x>h/2\). On the indicated \(P\)-ideal both
the trace and the quadratic norm reach that ground group.

\proofstep{2}{Domain of the quadratic norm adjoint}\hypertarget{proofstep:3926056}{}  The three statements of \eqref{calc:130b} hold for every nonzero \(c\), of arbitrary integral height \(h=-v_F c\), even \(h\le j\) as needed in \eqref{calc:218c}. The element \(r_c\) is obtained from the Laurent expansion with no sign restriction on its initial exponent. Then \(v_P(r_c y)>-j/2\) on exactly the indicated domain and \(v_F((N r_c-c)N y)\ge -h+j/2+v_P y>0\). The square estimate uses only \(v_P(d^2-D_0)\ge-j\) and the relative order \(j\) in \(r_c^2/c\). Only the subsequent assertion about the leading term of the pullback character requires \(h>j\).

The construction in \eqref{calc:130b} works at \(h=j\) as well. Apply it
to an ordinary coefficient \(c_\kappa\) of \(\kappa\). Since
\(\kappa_P=1\), duality gives \(v_P(c_\kappa+\Delta)\ge-3j/2\).
Squaring this sum, the mixed term has grade at least
\(2e-4j\ge-3j\). By \eqref{calc:130b},
\(v_P(c_\kappa(c_\kappa+D_0))\ge-3j\).
We may change the plus to minus since \(v_P(2c_\kappa)\ge-j\).
It follows that
\begin{equation}\label{calc:130c}
\fitmath{.86\linewidth}{v_F(D_0-c_\kappa)\ge-j/2,\qquad
 v_F(D_0^2-c_\kappa^2)\ge-j .}
\end{equation}
In particular \(v_FD_0=-j\).

\proofstep{3}{Calculating the two scalar orders}\hypertarget{proofstep:3927099}{} 

On \(v_D x\ge R\) write
\(\Lambda'(1+x)=\psi_D((\beta+a)x),\qquad v_Da\ge1-w-m .\)
Indeed \(2R\ge m\) and \(2R-s+w=1+l-2j>0\), so the quotient
by the linear phase at \(\beta\) is additive there and is one
on grade \(m\). For \(h>j\) set
\begin{equation*}
\fitmath{.987\linewidth}{k=|s-4h|,\quad z=\Delta/(\beta+c),\quad
 y=\begin{cases} z&4h<s,\\ -\beta z/c'&4h>s,\end{cases}
 \qquad B(c)=\Tr_{D/P}(a/(\beta+c)).}
\end{equation*}
Write \(\rho=\Lambda'/\Lambda\). With \(I=0\) in the lower case
and \(I=1\) in the upper, the ratio of the induced scalar root
to the compact one is
\begin{equation}\label{calc:130d}
\fitmath{.86\linewidth}{\rho(\beta+c)^{-1}
 \psi_F(Ic_\kappa^2/c)\,
 \psi_D((1-I)\Delta)\,
 \Lambda'(1+z)^{-1}\chi_D(1+y)^{-1}.}
\end{equation}
In fact in the two lower expressions the additive arguments
differ by \(\Delta\), the ratio of field arguments is \(1+z\),
and $\lambda_{P/F}^2=\kappa(-1)$ cancels the unramified
factor at the odd valuation $v_D(\beta+c')=-s$. In the two upper expressions the
additive arguments are both \(\beta\), the valuation is even,
and the ratio of scalar arguments is
\((1+\beta/c')/(1+\beta/c)=1+y\). The upper reference gives
\[
 \frac{\lambda_{P/F}^2 w_P(\chi_P)^2}{w_F(\chi)^4}
 =\left(\frac{w_F(\kappa\chi)}{w_F(\chi)}\right)^2
 =\psi_F(c_\kappa^2/c).
\]
The first equality is induction for $\chi_P$. For the second,
apply the scalar sum rule in the proof of Lemma~\ref{calcs:D1.4}
to $\kappa\oplus\kappa$, of determinant one and coefficient
$c_\kappa^2$, since $2h>3j$. This
calculation uses the rank-two scalar law over \(P\), whose test
Swan \(2h-j\) is on the indicated side of \((s-2j)/2\).

Now \(v_Dz\ge(s+k)/2-2j\ge R\), and
\(v_D y\ge 2h-2j+k>h-j/2 .\)
For the strict inequality use \(h+k>3j/2\). The relative norm
of \(y\) thus reaches the ordinary ideal of \(\chi_P\), as does
its trace by \(v_P\Tr_{D/P}y\ge(v_Dy+l)/2\).
In the lower case \((\beta+c')z=\Delta(1+z)\), and the excess
\(\Delta z\) has grade at least \(k-4j\). In the upper case
\(\beta z+c'y=0\). Thus the last three factors of \eqref{calc:130d}
reduce to
\begin{equation}\label{calc:130e}
\fitmath{.86\linewidth}{\psi_F(-cN_{P/F}B(c))\,\psi_P(-c'N_{D/P}y) .}
\end{equation}
Here we used \eqref{calc:130b}, since
\(v_P B(c)\ge h+(1+k-2j)/4>h-j/2\).

Put \(U=c^2/(A+c^2)\) below and \(U=A/(A+c^2)\) above, so
\(v_P U=k\). Directly in the raw \(P\)-character,
\begin{equation}\label{calc:130f}
\fitmath{.86\linewidth}{-c'N_{D/P}y\equiv
    -D_0U-D_0 c\Delta/(A+c^2)+I D_0\Delta/c
                                      \pmod{\pp_P^{1-j}} .}
\end{equation}
Indeed the exact expressions are \(-c'\Delta^2/(A+pc+c^2)\)
and \(-A\Delta^2/(c'(A+pc+c^2))\), respectively.
Both have order at least \(k-2j\). Omitting \(pc\) gains
\((l+k)/2>j\), and replacing \(\Delta^2\) by \(D_0c\) gains
\(j\). Above, expanding \(c/c'\) through its linear term gains
\(2(h-j)>j\) in the error. To see the signs, write
\(H=A+c^2\). The two reduced expressions are
\[
 -D_0\frac{c^2+c\Delta}{H},\qquad
 -D_0\frac{A}{H}\left(1-\frac{\Delta}{c}\right)
 =-D_0\frac{A}{H}-D_0\frac{c\Delta}{H}+D_0\frac{\Delta}{c}.
\]
This proves \eqref{calc:130f}.
The last phase above equals \(\psi_F(D_0^2/c)\) by \eqref{calc:130b}
at \(D_0/c\), since \(h>3j/2\). It cancels the permutation
factor in \eqref{calc:130d} by \eqref{calc:130c} and \(e+h>2j\).
The middle phase is
\(\psi_F(-D_0^2c^3/N_{P/F}(A+c^2))\), using \eqref{calc:130b} at
\(D_0c/(A+c^2)\), of order at least \(2h-2j\) above and
\(2h-2j+k\) below. Both exceed \(h-j/2\).

Write \(B_0=\Tr_{D/P}(a(p-\beta))\),
\(B_1=\Tr_{D/P}a\), and
\(C_1=N_{P/F}B_0,\qquad C_3=N_{P/F}B_1+D_0^2 .\)
We have \(B(c)=(B_0+cB_1)/(A+pc+c^2)\).
The two terms separately in \(B(c)\) have order at least
\(h+(1+k-2j)/4\). The mixed term in the norm thus has, after
multiplication by \(c\), ground order at least
\((1+k-2j)/4+j/2>0\) by the trace. Replacing
\(N_{P/F}(A+c^2)\) by \(P_\beta(-c)\) in the middle phase of
\eqref{calc:130f} has no cost either. Its relative error has ground order
at least \((l+k)/4\), while
\(v_F(D_0^2 c^3/N_{P/F}(A+c^2))\ge h-2j\) above and
\(\ge h+k-2j\) below. Thus \eqref{calc:130d} is exactly
\begin{equation}\label{calc:130g}
\fitmath{.86\linewidth}{\rho(\beta+c)^{-1}\,\psi_P(-D_0U)
       \psi_F\left(-\frac{C_1c+C_3c^3}{P_\beta(-c)}\right).}
\end{equation}
At \(0<h\le j\) the ratio is one whenever \(\rho\) kills
\(U_D^{2j}\). Indeed \(\chi_P\) has Swan at most \(j\), while
the relative ordinary grade \(m>2j\) makes its determinant twist
trivial there. On the quartic group \(v_D(c/\beta)=s-4h\ge m\).
The linear trace cancels the compact endpoint displacement and
\(\chi_D(1+c/\beta)=1\), by the trace gain \(w\ge4j\) and
\(2(s-4h)>4h\). Both sides therefore give the common standard
root multiplied by \(\chi(N_D\beta)^{-1}\). The same conclusion
holds for tame and unramified twists directly.

\proofstep{4}{Two phases as one label correction}\hypertarget{proofstep:3931700}{} 

For \(x=f(\beta)\in D^\times\), with \(f\) the valuation-basis
polynomial of degree at most three, put
\(T(x)=\beta f'(\beta)/f(\beta)\pmod{\pp_D^w}.\)
This is an additive homomorphism from the multiplicative group.
Indeed each monomial of \(f\) has grade at least \(v_Dx\).
In reducing a product modulo \(P_\beta\), division preserves that
weighted bound since the polynomial is monic and all its roots
have grade \(-s\). Differentiating the subtracted multiple costs
no more than the original product grade after multiplying by
\(\beta\), and gains \(w\) by
\(v_D P'_\beta(\beta)=-3s+w\). Thus the product rule survives
modulo grade \(w\), just as in \eqref{calc:107f}. We have \(T(\beta)=1\),
\(T(1+x)\) of grade at least \(v_D x>0\) on principal units,
and in fact
\begin{equation}\label{calc:130h}
\fitmath{.86\linewidth}{T(U_D^{2j})\subset\pp_D^{2j+1},\qquad
 T(x)\equiv n(x)\pmod{\pp_D^{2j+1}}\quad(x\in P^\times),}
\end{equation}
where \(n(x)\bmod4\) is determined by \(-s n(x)\equiv v_Dx\bmod4\).
This definition applies to every \(x\) and is additive modulo four.
The first inclusion follows since a monomial of grade \(2j\)
has even exponent. For the second, \(A=-\beta^2+p\beta\)
differs from \(-\beta^2\) relatively by grade at least \(l\ge2j\).
Thus \(T(A)\equiv2\) at the asserted precision. Every element of
\(P\) has the form \(b_0+b_1 A\) with distinct grades for the
nonzero summands. Consequently its logarithmic derivative is
\(T(A)b_1 A/(b_0+b_1 A)\), congruent to zero or two according to
the dominant term since \(v_D2=4e\ge2j\). This gives \eqref{calc:130h}.
One can use any lift of \(n(x)\) as \(v_D4>2j\).

Let \(\operatorname{pr}_P\) be the projection along \(P\beta\).
It preserves valuation bounds by parity. Put
\begin{equation}\label{calc:130i}
\fitmath{.86\linewidth}{C_*=(C_1+C_3\beta^2)/P'_\beta(\beta),\quad
 \mathcal M(\Lambda')(x)=
 \psi_P\!\left(-D_0\operatorname{pr}_P(T(x)-n(x))\right)
 \psi_D(-C_*T(x)).}
\end{equation}
Indeed the trace estimates give
\(2v_P B_0\ge1-2j-m-s,\qquad 2v_P B_1\ge1-2j-m.\)
Thus \(v_D C_1+3s,\ v_D C_3+s\ge1-2j\), using \(s>6j\)
for \(D_0^2\). Hence \(v_D C_*\ge1-2j-w\). The first
phase needs precision \(2j+1\) in \(D\) and the second needs
only \(2j\). Both are available since \(w\ge4j\). Formula \eqref{calc:130h}
shows that this character kills \(P^\times U_D^{2j}\), and it
takes value one at \(\beta\) because
\(\Tr_{D/F}C_*=0\) by polynomial interpolation.

At \(x=\beta+c\), \(T(x)=\beta/(\beta+c)\), and its projection
is \(A/(A+pc+c^2)\). Below, \(n=1\) and the difference is
\(-U\) modulo \(P\)-grade \(j+1\). Above, \(n=0\) and the
projection is \(U\) to that precision. The sign of \(U\) does
not affect its phase since \(v_P(2D_0U)\ge2e-2j+k>-j\).
By the partial fractions of \eqref{calc:118b},
\begin{equation*}
\fitmath{.987\linewidth}{\Tr_{D/F}(C_*T(\beta+c))
           =(C_1c+C_3c^3)/P_\beta(-c).}
\end{equation*}
Thus the two phases in \eqref{calc:130g} are exactly \(\mathcal M(\Lambda')\)
at that argument. This also proves independence of the representative
\(a\) by scalar generation, since the shifts of height at most
\(j\) give arguments in \(\beta U_D^{2j}\).

\proofstep{5}{Inversion and transfer to the unramified quadratic extension}\hypertarget{proofstep:3934971}{} 

The map \(\Lambda'\mapsto\Lambda'/\mathcal M(\Lambda')\)
is bijective on the enhanced labels at this fixed coefficient.
For a given \(\Lambda\) iterate
\begin{equation}\label{calc:130j}
\fitmath{.86\linewidth}{\Lambda'_0=\Lambda,\qquad
             \Lambda'_{i+1}=\Lambda\,\mathcal M(\Lambda'_i).}
\end{equation}
The first change kills \(U_D^{2j}\) and \(m>2j\). Suppose a
change kills \(U_D^L\), \(R<L\le2j\). The change in \(a\)
has grade at least \(1-w-L\), so each lower bound for \(v_P B_i\)
improves by \((m-L)/2\) for the difference. In a quadratic norm
difference the pure term has twice this gain and the mixed trace
has the extra gain \(j/2\) over the ground valuation of the product.
Put \(u=m-L\), so \(0<u<j\). In quartic grades the
improvements for the pure and mixed terms are at least \(2u\)
and \(u+2j\), respectively. The term \(D_0^2\) is fixed.
Thus the bound for \(v_D C_*\) improves by \(2u\) for the
difference. The first phase in \eqref{calc:130i} cancels identically.
The second kills \(U_D^{L'}\) for
\[
 L'=2j-2u,\qquad m-L'=m-2j+2u>2u .
\]
Indeed \(v_DT(1+x)\ge L'\) at that grade and
\(1-2j-w+2u+L'=1-w\). In particular the successive
quotients gain at least one grade, with the distance from \(m\)
more than doubling until the stopping grade is reached.
When \(L\le R\) the corrections are identical. Thus \eqref{calc:130j}
stabilizes and the same contraction proves uniqueness.
Conversely the quotient by \eqref{calc:130i} is an enhanced label with
the required determinant and standard value. This is an inverse
on labels for the stated \(D,P,\beta\). No uniqueness of a
presentation of an isomorphism class has been used.

Let \(K/F\) be unramified quadratic. The ordinary unramified
lifts of the quartic and the relative rank-two label are their
norm pullbacks times the unramified sign \((-1)^v\).
The additional rank-two normalization pulls back trivially and
\(\kappa_K(-1)=1\). The same \(d\) works for \(PK\).
To see the mixed term explicitly, let \(\sigma,\tau\) act on
\(PK\) over \(K,P\), respectively. For \(y\in PK\) one has
\[
 \begin{aligned}
 &N_{P/F}(\Tr_{PK/P}y)-\Tr_{K/F}(N_{PK/K}y)\\
 &\qquad=y\,\sigma\tau(y)+\sigma(y)\tau(y)\\
 &\qquad=N_{K/F}(\Tr_{PK/K}y)-\Tr_{P/F}(N_{PK/P}y).
 \end{aligned}
\]
The middle line is the trace from the third quadratic field.
In the last line the two terms have ground grades at least
\(v_{PK}y+j\) and \((2v_{PK}y+j)/2\), respectively. Both are
positive on \(v_{PK}y>-j/2\). Applying \(\psi_F\) and the
defining equation of \(d\) to the first line proves
\(\psi_K(N_{PK/K}y)=\psi_{PK}(dy)\) on that ideal.
The same \(a\) works for \(DK\)
by \(2R\ge m,\ 2R-s+w>0\) on the extra norm term. Thus
\(D_0,C_1,C_3,C_*\) all embed unchanged. The logarithmic
derivative of the norm is the relative trace of the logarithmic
derivative modulo grade \(w\), by the product rule, and
\(n(Nx)=2n(x)\bmod4\). Projection commutes with trace. Consequently
the corrections in \eqref{calc:130i} and their iterates commute with this
norm. Applying \eqref{calc:130g} over \(K\) gives the unramified quadratic
inducing tests by the compact lift formula as in \eqref{calc:110a}.

The induction from \(P\) is irreducible of Swan \(s\), since its
single slope is \(s/4\) by the subgroup formula and any constituent
has integral Swan. Its determinant equals \(\Lambda|_{F^\times}\)
by induction and the common restriction on \(P^\times\).
We have therefore proved the determinant, all signed scalar tests
and all unramified quadratic inducing tests, including scalar
translates, for the corrected quadratic block throughout \eqref{calc:130a}.
The other rank-two comparisons and passage to classes require
additional arguments. In particular this construction allows a
primitive rank-two block without imposing that its compact field
induce the arithmetic representation.
\end{proof}

\begin{proposition}[The scalar and inverse theorem from conjugate distances]\label{calcs:D2.10}\label{calc:131}\label{calc:131a}
Let \(1\le K\le4e\) be an integer. For a totally ramified
quartic presentation of odd Swan conductor \(s\), write \(w\)
for the wild different and \(b_{ij}\) for the three increments of
a normalized uniformizer as in \eqref{calc:111a}. Suppose
\begin{equation}\label{eq:calculation-77}
\fitmath{.86\linewidth}{s>4K,\qquad w\le2K,\qquad \max b_{ij}\le K.}
\end{equation}
Then the scalar construction and inverse hold on isomorphism
classes and scalar-twist orbits, including unramified quadratic
tests. The arithmetic family consists of character inductions from
these quartics. No general induction assertion at smaller conductors
is assumed.
\end{proposition}
\begin{proof}
For \(K=3e\) the proposition covers
\(s>12e\) whenever \(w\le6e\) and all three increments are at most
\(3e\). It includes every primitive defining quartic, since its
increments are \(w/3\) and \(w<6e\).

At \(K=4e\) use Proposition~\ref{calcs:D2.3}.
For \(w\le K\) use \eqref{calc:112a} at the fixed
coefficient. Hence assume \(K<4e,\ K<w\le2K\), and put
\begin{equation*}
\fitmath{.987\linewidth}{G=w-K,\quad H_0=\lfloor(w+K)/2\rfloor,\quad
 \alpha=H_0-K=\lfloor G/2\rfloor,\qquad m=(s+1)/2 .}
\end{equation*}
In particular \(0<G\le K<4e\) and \(w\ge2G\). All grades here
are in the quartic valuation, including \(v_D(2)=4e\), except when
explicitly measured by \(v_F\).

\proofstep{1}{The quadratic coefficient and a square-root substitution}\hypertarget{proofstep:3939945}{} 

Choose \(a=\kappa\beta^\epsilon\) a normalized uniformizer and write
\(p(X)=X^4+p_3X^3+p_2X^2+p_1X-\pi\), where \(\pi=-N_Da\).
The distance condition of Proposition~\ref{calc:131a} is equivalent to
\begin{equation}\label{calc:131b}
\fitmath{.86\linewidth}{v_Dp_2\ge2+G .}
\end{equation}
Indeed \(v_Dp_3\ge1+w,\ v_Dp_1\ge3+w\) by the trace ideal applied to
\(a\) and \(a^{-1}\). The coefficient of \(X\) in \(p(a+X)/X\)
is \(6a^2+3p_3a+p_2\). Under the distance condition it has grade
at least \(2+w-\max b_{ij}\), by adding products of two conjugate
differences. This proves \eqref{calc:131b}. Conversely in \(p(a+X)/X\) the
constant term has grade \(3+w\). At \(v_D X>1+K\), the linear
term has strictly larger grade by \eqref{calc:131b}, the quadratic coefficient
\(4a+p_3\) has grade at least \(1+w\), and the cubic term has
grade \(>3+w\). There is no root there. In particular \eqref{calc:131b}
survives the companion moves of \eqref{calc:116b} at every precision \(r\ge m\),
since the weight change is at least \(r+4\) and \(m>w\).
The different is unchanged as in \eqref{calc:116a}.

Set \(E(x)=e_{2,D/F}(x)\). Its polar has gain \(w\) by the trace
ideal. For every \(x\in D\),
\begin{equation}\label{calc:131c}
\fitmath{.86\linewidth}{\begin{aligned}
 v_D E(x)&\ge2v_Dx+G,\\
 v_D(E(a^2x)-\pi E(x))&\ge2v_Dx+4+2G .
 \end{aligned}}
\end{equation}
To prove the first bound use the valuation basis \(1,a,a^2,a^3\).
The first two cases use \(E(1)=6\) and \eqref{calc:131b}. For \(a^2\) use
\(E(a^2)=p_2^2-2p_1p_3-2\pi\). For \(a^3\), the equation of \(a\)
gives \(a^4/\pi\in U_D^G\), so \(a^3\) agrees relatively with
\(\pi/a\) through grade \(G\). Since \(E(\pi/a)=-\pi p_2\), the
crude bound on the pure difference and the polar bound prove the
assertion. More precisely, \(E(a^3)+\pi p_2\) has grade at least
\(6+2G\).

For the second bound it suffices to use the same four basis elements
since the polar has gain \(w\ge2G\). At \(1\) the difference is
\(p_2^2-2p_1p_3-8\pi\), of grade at least \(4+2G\). At \(a\) use
the just proved bound and \(v_D(2)>G\). For \(a^2,a^3\) replace
\(a^4\) by \(\pi\) in the first argument, using the polar and pure
difference bounds at precision \(2G\), and apply the first two
cases. This proves \eqref{calc:131c}. In particular if the bound in \eqref{calc:131b} is
strict, the first gain in \eqref{calc:131c} is also strict, since \(G<4e\).

Take \(t\ne0\), \(h=-v_Ft\), and the elements \(A,B,r_t=A+Ba^2\)
of \eqref{calc:122g} from the even and odd Teichm\"uller digits of \(t\) in
\(\pi\). Then
\begin{equation}\label{calc:131d}
\fitmath{.86\linewidth}{\begin{aligned}
 &v_Dr_t=-2h,\qquad r_t^2/t\in U_D^G,\qquad
          v_D(N_Dr_t/t^2-1)\ge2G,\\
 &v_D\big(E(r_ty)-tE(y)\big)\ge -4h+2v_Dy+2G .
 \end{aligned}}
\end{equation}
Indeed \(v_D(A^2+\pi B^2-t)\ge-4h+4e\). The first line follows
by \(a^4/\pi\in U_D^G\) and the exact norm identity of \eqref{calc:122g},
with its last summand gaining \(2w\) and the first inner expression
gaining \(G\) after normalization. The second line follows by
expanding \(E(Ay+Ba^2y)\), using \eqref{calc:131c} and the polar gain \(w\ge2G\).

\proofstep{2}{Stationary phase with the improved grades}\hypertarget{proofstep:3943136}{} 

Keep \(J_b,L'_b\) of \eqref{calc:122a}. At \(N=\max(s,4h)\) use
\begin{equation}\label{calc:131e}
\fitmath{.86\linewidth}{I_N=\lfloor(N-G)/2\rfloor+1,\qquad
 L_N=\lceil(N-w-K)/2\rceil,\qquad I_N+L_N=N+1-w .}
\end{equation}
At zero set \(N=s\). Write \(L=L_N,\ L'=L'_N\).
Since \(N-w>2K\), \(2L\ge J_N,\ 4L+w>N,\ 2L+L'+w>N\).
The trace and third-coefficient bounds of \eqref{calc:117a} remain valid,
the latter by the third Newton identity. Thus for a true ordinary
arithmetic label on \(J_s\), \eqref{calc:122c} holds on \(L_s\) including the
cubic term. The quadratic refinement alone is one on \(J_s\).

The ordinary scalar pullback at \(I_N\) follows from
\(I_N+w>N/2,\ 2I_N+G>N,\ 3I_N+w>N,\ 4I_N>N\).
On \(L\) the norm increment reaches the scalar ordinary group since
\begin{equation*}
\fitmath{.987\linewidth}{L+w>N/2,\quad 2L+G\ge N-2K>N/2,\quad
 3L+w>N/2,\quad 4L\ge2N-2w-2K>N/2 .}
\end{equation*}
Also \(3L+w+G\ge3N/2+(w-5K)/2>N\). Hence \eqref{calc:122d}
holds exactly as there, with the genuine scalar offset on the
ground trace. No replacement of the valuation of two has been
made in that identity.

For the additive coefficient use directly
\begin{equation}\label{calc:131f}
\fitmath{.86\linewidth}{\psi_D(d(t)y)=\psi_F(tE(y))
              \qquad(v_Dy\ge J_{4h}),\qquad d(0)=0 .}
\end{equation}
The polar vanishes on this domain and the character is trivial on
grade \(I_{4h}\). Thus \(v_Dd(t)\ge-2h-H_0\). The equality with a
half-square in \eqref{calc:117f} is unnecessary and may fail on this domain.
On \(J_N\) the Gaussian in \eqref{calc:122d} is precisely
\(\psi_D(-d(t)y)\), selecting the coset of \eqref{calc:122e}, contained in
grade \(L\) since \(N-2h-H_0\ge L\). The cubic is constant there by
\(2L+L'+w>N\). The four norm increments of \eqref{calc:122e} are killed since
\(3L+L'+w>N,\ 2L+2L'+G\ge2N-w-2K>N,\ 4L'\ge2N-2w>N\).
This proves \eqref{calc:122f}, with the upper denominator \(G_F(t,u_t)^4\).

Fix \(d_1=d(1)\). On \(J_{4h}\), \(r_ty\) reaches \(J_0\), and
\eqref{calc:131d} makes the difference character for \(d(t)-r_t d_1\) trivial
on grade \(2h-G+1\ge J_{4h}\). Consequently
\(v_D(d(t)-r_t d_1)\ge-2h-K=-2h-H_0+\alpha .\)
The four norm-difference gains in \eqref{calc:122g} are now
\(\alpha+w,2\alpha+G,3\alpha+w,4\alpha\), all at least \(4\alpha\).
The two final precisions in \eqref{calc:122h} suffice by
\begin{equation*}
\fitmath{.987\linewidth}{N-3h-H_0+\alpha=N-3h-K>0,\qquad
 2N-6h-3H_0+\alpha+w\ge N/2-2K>0 .}
\end{equation*}
We obtain exactly \eqref{calc:122h} with the new \(d_1\), including the
independence of both supplements from the arithmetic label.

The projection in \eqref{calc:122i} applies with precision \(G\), since
\(G\le4e\) and \(\beta^4\) has a ground approximation of that
precision. Therefore on \(U_D^G\) the cubic sum \(S\) satisfies
\(v_DS\ge(s+G)/2\) and
\(v_D(d_1^3 S)+w\ge(s+G)/2-3H_0+w\ge s/2-2K>0 .\)
The norm supplement respects all relations and kills \(U_D^{2K+1}\)
by \(s-4H_0+w\ge s-w-2K>0\). The formal Gaussian proof of
\eqref{calc:107e}--\eqref{calc:107o} is unchanged, including the full formal offset argument
of \eqref{calc:114c}. The two Fourier identities \eqref{calc:118c} use \(L_s,I_s\) and
the quadratic part of \eqref{calc:122c}, with the same localization proof as
after \eqref{calc:122j}. Both odd unit exponents at grade \(n\), or a change
of that grade, have lower bound \(-s+n+2L_s+G\ge n-2K\).

\proofstep{3}{Ground discriminant and its transport}\hypertarget{proofstep:3946586}{} 

Keep \(K<w\le2K\) and \(K<4e\) throughout this calculation.
Relabel the coefficients of \(p\) in this paragraph as
\(p=X^4+aX^3+bX^2+cX+d\). Their grades at weights \(1,2,3,4\)
have respective excesses at least \(w,G,w,0\).
At a uniformizer root the even-index derivative terms
\(2bX+4X^3\) have grade \(>3+w\), since \(4e+G>w\) and
\(w\le2K<8e\). As \(p'\) there has grade \(3+w\), precisely
one of \(a,c\) realizes its indicated lower bound. In particular
\(w\) is odd. Put
\(U=c^2+a^2 d,\qquad V=U-abc/3.\)
Both have grade \(6+2w\). Expanding the resultant of \(p,p'\) gives
\begin{equation}\label{calc:131g}
\fitmath{.86\linewidth}{\begin{aligned}
 Z=\operatorname{disc}(p)+27V^2
    ={}&-4a^3c^3+4a^2 b^2c^2+48a^2c^2d-4 b^3 U+16 b^4 d\\
       &+144 b d U-80 a b^2 c d-192 a c d^2
                             -128 b^2 d^2+256 d^3 .
 \end{aligned}}
\end{equation}
Every term has grade at least \(12+4w+8e-2K\). Explicitly,
the lower bounds after subtracting \(12+4w\), in order, are
\begin{equation*}
\fitmath{.987\linewidth}{\begin{gathered}
 8e+2w,\quad 8e+2G,\quad 16e,\quad 8e+w-3K,\quad 16e-4K,\\
 16e-w-K,\quad 16e-2K,\quad 24e-2w,\quad
                       28e-2w-2K,\quad 32e-4w .
 \end{gathered}}
\end{equation*}
We use \(G=w-K,\ K<w\le2K,\ K<4e\). Thus the discriminant
square class is represented by
\(-27(1-Z/(27V^2))\), where the increment in parentheses has
grade at least \(8e-2K\). The factor \(-27\) itself lies in
\(1+4\OO_F\). By the ground Hilbert pairing as in \eqref{calc:123a}
the determinant character kills ground increments of quartic grade
\(>2K\). This completes the generation argument of \eqref{calc:107p}--\eqref{calc:107q}
and \eqref{calc:122k} with kernel \(U_D^{2K+1}\).

Under a companion move of weight at least \(r+4,\ r\ge m>w\),
each of the four coefficient changes has excess at least \(r\)
over its weight. Consequently the change of any displayed monomial
in \eqref{calc:131g} has the indicated grade bound increased by \(r-w\).
This follows by expanding the difference into terms with a changed
coefficient and holds even for vanishing coefficients. Likewise
\(V\) changes relatively by grade at least \(r-w\).
The ratio of the two discriminant representatives therefore has
increment of grade at least
\(8e-2K+r-w .\)
At a test grade \(n\) with \(n+r\ge s\), adding \(n\) makes
this bound strictly greater than \(8e\), since \(s>4K,\ w\le2K\).
This proves the ground portion of \eqref{calc:123a}.

\proofstep{4}{Inversion, including both parity checks}\hypertarget{proofstep:3949092}{} 

In the contraction after \eqref{calc:122k} the new bound for the quadratic
term at \(L_s\le R\le J_s-1\), \(A=s-w-R,\ k\ge R-1\) is
\(-s+2A+k+G\ge s-w-K-R-1\ge0 .\)
Here \(s-w\) is even and exceeds \(2K\). The last bound can vanish
only at \(s-w=2K+2,\ R=K+1\). If \(R\not\equiv2\pmod4\), the
needed odd increments have \(k\ge R\), so the actual bound is positive.
Otherwise \(K\equiv1\pmod4\), and \(w=s-2K-2\ge2K-1\).
Since \(w\le2K\) is odd, \(w=2K-1\) and \(G=K-1\equiv0\pmod4\).
Then \eqref{calc:131b} is strict by ground divisibility of \(v_Dp_2\) by four.
The strict gain in \eqref{calc:131c} supplies the missing grade. This also
applies to the pure quadratic changes at \eqref{calc:107q}, with their polar
controlled by \(w>G\). The other bound \(A+k\ge s-w-1\ge J_s\)
is unchanged. Thus the fixed-coefficient inverse and prescribed
discrepancy \eqref{calc:122l} follow exactly as there.

For the remaining transport in \eqref{calc:123a} it suffices to take
\(J_s\le n\le2K,\ r\ge m,\ n+r\ge s\).
Now \(J_s\ge K+2\) by the parity of \(s-w\). Hence in \eqref{calc:123b}
\(k\ge n-1>K\). The polar trace product there has grade at least
\(1-s+2L_s+2w\ge1+G>0\). The change of increment is constant
on the indicated coset by \(k-s+2L'_s+G\ge k-K>0\) and
\(k-s+L_s+L'_s+w\ge k-K/2>0\). The coefficient transport still
uses \(1-s+2J_s+r>0\). The three bounds \eqref{calc:123c}, now using \(G\)
in the middle one, are positive by
\begin{equation*}
\fitmath{.987\linewidth}{k+r-w-K>0,\qquad
        k+2r-2w-2K\ge 2s-n-1-2w-2K>0 .}
\end{equation*}
The cubic character is already one on \(U_D^{J_s}\) by \(J_s>G\).
The comparison of \(d_1\) in \eqref{calc:123a} uses precisely \eqref{calc:131f}, with
\(2J_0+r>0\). Thus the norm exponent difference is killed by
\(s-4H_0+n+r-w\ge2s-3w-2K>0\). This proves all of \eqref{calc:123a}.
The compact fixed point \eqref{calc:123d} follows with \(2J_s>2K\),
\(m>w\) and \(m+\lfloor w/2\rfloor-w=L'_s>K\).
In particular the improved precision suffices for Krasner, and
the family condition is invariant under the companion construction
by \eqref{calc:131b}.

For the unramified quadratic extension, \eqref{calc:122c} gives the embedded
offset exactly as after \eqref{calc:122l}. To embed \(d_1\) directly in \eqref{calc:131f},
write \(D'=D H\) over the unramified quadratic \(H/F\), and
\(\bar y\) for the conjugate over \(D\). Then
\begin{equation*}
\fitmath{.987\linewidth}{E(y+\bar y)-\Tr_{H/F}e_{2,D'/H}(y)
     =N_{H/F}\Tr_{D'/H}y-\Tr_{D/F}N_{D'/D}y .}
\end{equation*}
Indeed polarizing the second elementary coefficient gives the
product of traces minus the trace of the product. Both products
are invariant under the unramified involution, giving the displayed
identity directly over \(F\) as in the norm calculation following
\eqref{calc:130j}. At grade \(J_0\) the two terms have quartic grades
at least \(2J_0+2w\) and \(2J_0+w\), both positive.
The same projection and invariant trace as after \eqref{calc:122l} prove the
two supplementary identities. The formal calculation \eqref{calc:110a} still
uses the embedded quadratic refinement.

\proofstep{5}{Common line recovery and twists}\hypertarget{proofstep:3951898}{} 

The last upper break \(b_*\) of the permutation action satisfies
\(b_*\le3K/4\). In the primitive case use \(b_*=w/3\).
For a tower choose a quadratic intermediate \(R\) for which the
within-block break \(b\) is the largest increment. Indeed in the
nonnormal dihedral case the point stabilizer exchanges the two
cross-block letters, so the within-block increment is largest by
the ultrametric argument of \eqref{calc:124d}. In the normal case a closest
pair defines a block of size two if the closest distance is strict.
Its stabilizer gives the required intermediate. If all increments
coincide any quadratic intermediate works. Thus for \(j\) the
break of \(R/F\), \(w=b+2j\), we have
\begin{equation*}
\fitmath{.987\linewidth}{b\le K,\qquad j\le w/3\le2K/3,\qquad
              (b+j)/2=(w+b)/4\le3K/4 .}
\end{equation*}
We apply the tower subgroup theorem as in \eqref{calc:124a}. We use the common
subgroup \(W_F^{(s-K)/4}\) for all the fields of Proposition~\ref{calc:131a},
including \(w\le K\). The direct trace grades in \eqref{calc:124a} reach
\(J_s\) since \(s-w>2K\), and reach \(m\) at \(w\le K\) since
\(s-2K\ge m\). When \(w_0=0\), the nonlinear margin is at least
\(s-w-2K>0\). When \(w_0>0\), the cross-block margin is
\(s-w-2j-w_0\ge s-2w>0\) by \(w_0\le b\). For the within-block
quotient take the ratio first in the common field since
\(s-w-b>K\ge w_0\). This proves the intrinsic line recovery
and irreducibility as in \eqref{calc:124b}. The independence of both choices
now follows from the companion precision \(L'_s>K\) when \(w>K\)
and \eqref{calc:112a} when \(w\le K\). The common-chain argument preserves
\(w\), since \(m>w\) in both cases.

For \(w>K\) the displaced lower-twist coefficient \eqref{calc:124c}
uses \eqref{calc:131f} for the second elementary coefficient.
In particular, for \(4h<s\) its displacement relative to
\(\beta+q\) has grade at least
\[
 s-2h-H_0\ge m-H_0=L_s+((w+K)\bmod2).
\]
The three bounds in \eqref{calc:124d} follow from
\(4L_s\ge2s-2w-2K\ge m,\ 2L_s+w-\max b_{ij}\ge s-2K\ge m\)
and \(L_s+w\ge m\). Thus the same fixed-coefficient separation
proves twist equivariance and \eqref{eq:calculation-77} on isomorphism classes.
At \(w\le K\) the undisplaced construction of \eqref{calc:112a}
applies since \(s>4w\). For overlapping choices of \(K\), use
a common arithmetic coefficient on the true midpoint. Its inverse
at each choice gives the same central character and signed scalar
factors, so compact separation identifies the compact labels.
This also proves agreement with Proposition~\ref{calcs:D2.3}
where its range applies.

In particular a quartic defining field without a quadratic intermediate
has \(\max b_{ij}=w/3\). Taking \(K=\lceil w/2\rceil\) gives the
scalar and unramified comparison with inverse for odd
\(s>4\lceil w/2\rceil\). The corresponding arithmetic family consists
of inductions from characters. This statement is independent of the
primitive Weil bound \eqref{calc:129a}, which concerns a different family.
\end{proof}

\section{Ramified quadratic tests and the lower comparison}\label{sec:group-D2.11}\runningguide{Part \thepart\quad\S\thesection\qquad Ramified quadratic tests and the lower comparison}

For tests induced from the quadratic field of the construction,
we can compare the two restrictions directly. We then use the
quadratic refinement of the phase to extend the comparison to the
lower range.

\subsection{Induced tests and quadratic self-twists}

\begin{proposition}[Tests induced from the first quadratic field]\label{calcs:D2.11}
For the enhanced quadratic-block pair with \(s>6j\) and
\(l\ge2j\), let \(T=\chi\Ind_{P/F}\xi\) be a scalar translate of
an irreducible induction from the same quadratic field, of odd
core Swan conductor \(b\ge3j\). Its signed factors agree if
\begin{equation}\label{calc:132a}
\fitmath{.86\linewidth}{b\ge4j+1\qquad\text{or}\qquad
 \bigl(3j\le b<4j\ \text{ and }\ \max(s/4,\Sw\chi)>2j\bigr).}
\end{equation}
\end{proposition}
\begin{proof}
We use the enhanced tower and the pair \(\Pi,Y=\Ind_{P/F}V'\)
of \eqref{calc:130a}--\eqref{calc:130j}. Let \(\tau\) denote
the compact representation corresponding to \(T\), including the
scalar twist.
The two alternatives impose no bound on the second break beyond
\eqref{calc:130a}. In particular this gives every such test when \(s>8j\).

Let \(c\) be an arithmetic coefficient for \(\xi\), ordinary on
grades \(>(b-j)/2\), with \(v_P c=-b\). Absorb any scalar of
height below \(b/2\) in \(\xi\) and choose \(c\) anew. Otherwise
write \(h=\Sw\chi>b/2,\ q=c_\chi\) and set
\begin{equation*}
\fitmath{.987\linewidth}{\eta=\xi\chi_P,\quad d=c+q,\quad B=2h,\quad
       d'=d+\Delta,\qquad \Delta=d_{\rm add}r_q ,}
\end{equation*}
where \(d_{\rm add}\) denotes the element called \(d\) in \eqref{calc:130b}.
Thus \(d'\) is ordinary for \(\eta\) on grades \(>(B-j)/2\).
When the scalar is absent take \(q=\Delta=0,\ d'=d=c,\ B=b\)
and \(\eta=\xi\). In all cases \(v_Pd=-B,\ g=|s-2B|>0\).
We use a bar for the involution on \(P/F\).

\proofstep{1}{The arithmetic expression over the inducing field}\hypertarget{proofstep:3956617}{} 

Write \(I=0\) for \(s>2B\) and \(I=1\) for \(s<2B\), and put
\begin{equation*}
\fitmath{.987\linewidth}{F_d=(\beta+d)(\beta+\bar d),\qquad
  Z_d=P_\beta(-d)/d^{4I},\qquad
  L_d=\psi_D(2\beta+(1-I)(d+\bar d)).}
\end{equation*}
In these formulas \(P_\beta\) is the ground polynomial of Proposition~\ref{calc:130}.
Then
\begin{equation}\label{calc:132b}
\fitmath{.86\linewidth}{\frac{w_F(Y\otimes T)}{w_F(T)^{4I}}
           = L_d\,\Lambda(F_d)^{-1}\eta(Z_d)^{-1}.}
\end{equation}
Indeed restriction to \(P\) splits the test into \(\eta,\bar\eta\).
Induction gives the two rank-two scalar factors for \(V'\)
over \(P\), since \(\lambda_{P/F}^4=1\). The lower formula uses
the two full endpoints at \(\beta+d',\beta+\bar d'\).
Above the source divide by \(w_F(T)^4=w_P(\eta)^4\), also the
product of the two squared scalar references by conjugation.
This gives the two upper endpoints with the test arguments
divided by the squares of their leading coefficients. Changing
from normalized to raw trace characters gives exactly the right
side at \(d'\), initially with \(\Lambda'\). The unramified sign
in Proposition~\ref{calcs:D2.9} occurs twice at the same valuation and cancels. The test
argument is indeed the product of the two relative polynomials,
with the coefficients of the second conjugated and argument \(d'\)
held fixed. Explicitly, if \(f(X)=N_{D/P}(\beta+X)\), then
\[
 \eta(f(d'))\,\bar\eta(f(\bar d'))
 =\eta\big(f(d')\bar f(d')\big)=\eta(P_\beta(-d')) .
\]
In the upper case each relative denominator thus contributes
\((d')^2\) inside the same character. This gives the fourth
power in \(Z_{d'}\).

To replace \(d'\) by \(d\), suppose \(q\ne0\). For the two
pairs \((d_i,\Delta_i)=(d,\Delta),(\bar d,\bar\Delta)\) put
\begin{equation*}
\fitmath{.987\linewidth}{z_i=\Delta_i/(\beta+d_i),\qquad
   y_i=z_i\ (I=0),\quad y_i=-\beta z_i/(d_i+\Delta_i)\ (I=1).}
\end{equation*}
As in \eqref{calc:130d}--\eqref{calc:130e} we have \(v_D z_i\ge(s+g)/2-2j\ge R\),
\(v_Dy_i\ge2h-2j+g>h-j/2\). The traces and norms to \(P\)
lie in the ordinary ideal of the corresponding scalar. The two
linear terms cancel up to \(-\Delta_i z_i\) below, killed since
its grade is at least \(g-4j\). Above they cancel exactly.
The remaining factors for the two changes are
\begin{equation}\label{calc:132c}
\fitmath{.86\linewidth}{\prod_i\psi_D(-a z_i)
      \psi_P\big(-(d_i+\Delta_i)N_{D/P}y_i\big) .}
\end{equation}
Here \(a\) is the coefficient for \(\Lambda'\) used in \eqref{calc:130e}.
Any element of \(P\) differs from its conjugate by relative grade
at least \(j\), and addition of two identical terms gains at least
\(j\) in \(P\). The \(z_i\) therefore agree to relative grade
\(2j\) in \(D\), and the same holds for the \(y_i\). There is
no cancellation in \(\beta+d_i\). Thus the sum of the first two
exponents has grade at least \(1-w-m+R+2j>-w\). Each of the
two norm exponents has \(P\)-grade at least \(g-2j\). They agree
to relative grade \(j\), so their sum has grade at least \(g-j>-j\).
This proves that \eqref{calc:132c} is one.

Finally \(F_d\) differs from \(-A+N_{P/F}d\) relatively by
grade at least \(2j\) in \(D\): use \(\beta^2=-A+p\beta\),
\(v_Dp\ge-s+l\), and the trace gain on \(d\). The two dominant
orders \(-2s,-4B\) are distinct. Hence \eqref{calc:130h}--\eqref{calc:130i} remove
\(\Lambda'/\Lambda\) at \(F_d\), proving \eqref{calc:132b}.

\proofstep{2}{The norm in the test}\hypertarget{proofstep:3959777}{} 

Let \(f(X)=A+pX+X^2\) and \(u(X)=f(X)/X^{2I}\). Then
\begin{equation}\label{calc:132d}
\fitmath{.86\linewidth}{Z_d\in N_{P/F}(u(d))\,U_P^{2j+1}.}
\end{equation}
Indeed \(Z_d=u(d)\bar u(d)\), where the bar in the second factor
acts only on coefficients. Replacing \(d\) by \(\bar d\) there
changes the relative linear term by grade at least
\((l+g)/2+j>2j\). The other varying term involves \(d^2\)
or its inverse. Its relative order is \(g\), and conjugating its
argument gains \(2j\) since \(v_P2\ge j\).
For \(b\ge4j+1\) the field and coefficient can be shared by the
two rank-two labels as in \eqref{calc:18}. Their quotient restricts to
\(\kappa\) on the ground field and kills \(U_P^{2j+1}\).
Therefore \eqref{calc:132d} removes the quotient at \(Z_d\). This is exactly
the compact resultant of \eqref{calc:25}, with the upper reference divided out
when \(I=1\). For \(b/2<h<s/4\) the same formula follows by moving
the scalar to the compact source and expanding both norms at
\(\beta+q\), as in \eqref{calc:105d}. This proves the first part of \eqref{calc:132a}.

\proofstep{3}{The fourth power of the shifted standard factor}\hypertarget{proofstep:3960883}{} 

Suppose \(3j\le b<4j\) and \(k=\max(s/4,h)>2j\). In particular
\(k>b/2\). If \(I=1\) we have \(k=h>2j\). In that case
\begin{equation}\label{calc:132e}
\fitmath{.86\linewidth}{w_F(T)^4\,\eta(d)^4/\psi_P(4d)=1 .}
\end{equation}
For a character \(\phi\) put
\(K_P(\phi,x)=w_P(\phi)\phi(x)/\psi_P(x)\).
First compare \((\eta,d')\) and \((\chi_P,q+\Delta)\) at their
true ordinary coefficients. Their Swan conductors are both
\(m_0=2h-j\). When \(m_0\) is odd, both normalized factors are
one by the single Tate shell. For \(m_0\) even they are normalized
Gauss sums on \(P\)-grade \(m_0/2\) modulo the next grade. Their
polar forms agree because the coefficients have equal leading
digit. Hence the phases differ by an additive character. Translating
by its polar representative changes the Gauss sum by a fourth root
of unity, since a quadratic refinement of a binary pairing takes
values in fourth roots. Thus the fourth powers agree in both cases.

For either pair write \(x=d\) or \(q\), with true coefficient
\(x+\Delta\). The fourth power of the change from \(x+\Delta\)
to \(x\) has additive exponent
\begin{equation*}
\fitmath{.987\linewidth}{4\Delta-(x+\Delta)((1+\Delta/x)^4-1)
       \equiv -10\Delta^2/x\pmod{\pp_P^{1-j}} .}
\end{equation*}
Indeed \(v_P(\Delta/x)\ge h-j\), so the fourth-power increment
is in the ordinary group by \(h>2j\) and \(v_P2\ge j\).
The three omitted terms have orders at least \(h-2j,2h-4j,3h-5j\),
respectively. The displayed term has order at least \(-j\) and
is unchanged in the character when replacing \(d\) by \(q\),
since \(v_P(c/q)>0\). This proves equality of the fourth powers
at the two displaced arguments too. At \(q\), induction for
\(\chi_P\) gives
\(\lambda_{P/F} K_P(\chi_P,q)=K_F(\chi,q)^2\kappa(q)^{-1},\)
by scalar stability at \(h>2j\). Its fourth power is one. Indeed $K_F(\chi,q)^8=1$ directly
on the ground Tate shell. At odd Swan the factor is one. At
even Swan write its normalized Gauss sum as
$|V|^{-1/2}\sum_{x\in V}Q(x)$ on the middle residue quotient,
with perfect binary polar $B_Q$. In the square of this sum put
the second argument equal to $x+z$. Since
$Q(x)^2=B_Q(x,x)^{-1}$ is additive, orthogonality leaves only
$Q(z_0)$ for the unique $z_0$ with $B_Q(x,z_0)=Q(x)^{-2}$
for all $x$. This is a fourth root, as required.
This proves \eqref{calc:132e} also at $j=2e$.

\proofstep{4}{Arithmetic root over both inducing fields}\hypertarget{proofstep:3962850}{} 

Return to \(z=\beta+q\) and \(Z(X)=N_{D/F}(1+X/z)\).
For \(I=0\) there is no leading reference. For \(I=1\)
use \eqref{calc:132e} in \eqref{calc:132b}. In both cases the arithmetic root becomes
\begin{equation}\label{calc:132f}
\fitmath{.86\linewidth}{\frac{\psi_D(2z+c+\bar c)}
 {\Gamma(z^2U_A)\,\xi((N_Dz) Z(c))},\qquad
         \Gamma=\Lambda(\chi\circ N_D).}
\end{equation}
Indeed \(F_d=z^2U_A\) in \eqref{calc:105c}, and transitivity combines the
scalar label with \(\Lambda\). The additional \(K_F(\chi,q)^8\)
in \eqref{calc:105d} is one.

In \eqref{calc:105c}, \(Z(c)=\ell_A(1+x_A/c)\). It is a ground norm
from \(P\) times a unit of grade at least \(2j+1\). Indeed use
\eqref{calc:132d}, since \(N_D z\) is itself a norm and, when \(I=1\),
\(d^4/N_{P/F}(d)^2=(d/\bar d)^2\in U_P^{2j+1}\)
by \(v_P(c/q)>0\). The valuation basis \(1,c^{-1}\) now gives
\(\kappa(\ell_A)=1,\ v_P(x_A/c)\ge2j+1\).
Consequently \(R_{x_A}=1\) in \eqref{calc:105g}. More explicitly its scalar
height is at most \((b-2j-1)/2<j\) when positive, and the norm
in \eqref{calc:105g} has grade at least \(j\).
The central factor at \(N_Dz\) also has \(\kappa(N_Dz)=1\).
Thus \eqref{calc:132f} gives exactly the arithmetic side of \eqref{calc:105k} with
\(E_A=\xi(Z(c))\). The compact expression is \eqref{calc:105d}, including
the lower scalar move when \(b/2<h<s/4\). Now \eqref{calc:105j}--\eqref{calc:105l}
give equality since \(k>2j\) and \(\Gamma\) is ordinary above
order \(k/2\) at \(z\). This completes \eqref{calc:132a} including the
genuine small-core compact field. In all cases the slopes are
distinct and the Euler and conductor terms agree.
\end{proof}

\begin{proposition}[The quadratic-block correspondence on isomorphism classes]\label{calcs:D2.12}
For odd \(s>6j\) and relative break \(l\ge2j\), the enhanced quadratic-block construction is a bijection between the compact classes admitting such a presentation and the induced Weil classes whose rank-two block admits the corresponding odd compact presentation. It extends to scalar-twist orbits and preserves the determinant, signed scalar factors, and unramified quadratic tests; same-field ramified tests retain their stated range.
\end{proposition}
\begin{proof}
In Proposition~\ref{calc:130} put
\(n=(s+1)/2,\qquad S=s-2j,\qquad m=(S+1)/2=n-j>2j.\)
Assume \(s>6j\) odd and \(l\ge2j\). The two families in the
following assertion are specified by existence of presentations.

\noindent\(\bullet\)\enspace On the compact side take quartics with an enhanced presentation
  of \eqref{calc:130a}.

\noindent\(\bullet\)\enspace On the arithmetic side take \(\Ind_{P/F}V\), where
  \(P/F\) is ramified quadratic of break \(j\), and the rank-two
  representation corresponding to \(V\) over \(P\) admits an odd
  compact presentation of Swan \(S\) with defining quadratic of
  break \(l\ge2j\).

Allow \(P,j,l\) to vary in those conditions. The construction
of Proposition~\ref{calcs:D2.9} is a bijection on these isomorphism classes and their
scalar-twist orbits. In particular its determinant, signed scalar
tests and unramified quadratic tests hold in both directions.

Normalize \(a=\varpi_F^k\beta^\epsilon\) by \(4k-\epsilon s=1\).
Write \(q_a\) for its quadratic polynomial over \(P\) and \(p_a\)
for its quartic polynomial over \(F\), so
\begin{equation}\label{calc:133a}
\fitmath{.86\linewidth}{p_a=q_a q_a^\sigma ,}
\end{equation}
with \(\sigma\) the nontrivial automorphism of \(P/F\).
The relative coefficient for the character of conductor exponent
one on \(P\) is \(\pi_P^j\beta\). Thus \(a\) is also the normalized
relative uniformizer, obtained by scaling its \(\epsilon\)-power by
\(\varpi_F^k\pi_P^{-\epsilon j}\). In comparing conjugate data always
use the raw coefficient \(\sigma\beta\) and then normalize it.
The unramified label factor of Proposition~\ref{calcs:D2.9} is invariant under conjugation.

We measure distances by \(\partial=4v_F\) on the algebraic closure.
The within-pair distance is \(1+l\). The two cross distances are
both \(1+j\), by the sum \(w=l+2j\) and the ultrametric pairing
argument of \eqref{calc:124d}. In particular
\begin{equation}\label{calc:133b}
\fitmath{.86\linewidth}{\partial(q_a^\sigma(a))=2+2j .}
\end{equation}
The within-pair distance is strictly larger even when \(l=2j\).

We use the following consequences of the power-basis argument
\eqref{calc:111b}--\eqref{calc:111c}. For quartic types, isomorphism gives polynomial
agreement in weight \(n+4\), and that agreement suffices to transport
an ordinary type to the second coefficient, preserving its class.
Over \(P\) the same assertions for the relative rank-two types use
weight \(m+2\). The ground coefficient weights are \(4v_F\) and
\(2v_P\), respectively, and the variable has weight one. Indeed
in the quadratic case intertwining gives the common chain by the
same argument with a coefficient translating it by the odd integer
\(-S\). The two normalized uniformizer matrices then differ by
chain grade \(m+1\), so evaluating the first polynomial at the
second matrix gives grade at least \(m+2\). Conversely the last
column comparison gives grade \(m+1\) on the uniformizers and
grade \(1-m\) on the normalized coefficients, exactly the ordinary
annihilator. Telescoping on the two valuation-basis coordinates
gives equality of the extended groups after conjugation. Neither
direction needs a field separation estimate. Polynomial agreement
in either degree is equivalent to the corresponding evaluation
bound, by distinct valuation classes in the second power basis.
For uniqueness of the compact label at a fixed coefficient
use the scalar argument in the proof of Proposition~\ref{calcs:D2.3}.
Only Lemma~\ref{lem:two-scalar-integrals} and generation by
\eqref{calc:107p}--\eqref{calc:107q} enter that argument, independently of
the different or the recovery of arithmetic lines.
In degree two the same proof is immediate since the field elements
are scalars or scalar multiples of a single linear shift.

\proofstep{1}{Recovery from enhanced compact presentations}\hypertarget{proofstep:3968634}{} 

Take two enhanced presentations of isomorphic quartics. We use primes
for the second and order them so \(j\le j'\). Both field labels
are ordinary at their respective coefficients on grade \(n-j\).
We claim
\begin{equation}\label{calc:133c}
\fitmath{.86\linewidth}{\partial(p_a(a'))\ge n+j+4 .}
\end{equation}
Indeed first put the polynomial of \(a'\) into the companion
family of \(a\), with displacement of grade at least \(n+4\).
On the common chain take the power bases on the same cyclic
vector of grade zero. Their change belongs to \(1+\frP^n\),
so the transported character is the second character on the
common extended group. This identifies the two discrepancies
in exactly the coordinates needed for the last-column pairing.
We now apply \eqref{calc:116d}--\eqref{calc:116e} on grade \(n-j\). The two ordinary values
there force the last-column displacement into grade \(n+j+4\).
For clarity this use does not require \(n>w\). The trace errors
in \eqref{calc:116d} have grades at least \(1+(n-j)\) and \(1-n+2(n-j)>0\).
The inverse-matrix error of \eqref{calc:116e} has grade at least \(2n-s=1\).
The pairing uses \(v_Dp_a'(a)=3+w\), and its annihilator at
\(n-j\) is exactly grade \(s+5-(n-j)=n+j+4\).
No constancy of the different along the companion move is used.

Since \(n+j>4j\), \eqref{calc:133c} gives a root of \(p_a\) within distance
of grade strictly greater than \(1+j\) from \(a'\). Exactly one
pair is this close, by \eqref{calc:133b}. The absolute stabilizer of \(a'\)
preserves that pair, thus \(P\subset D'\) after choosing the
corresponding embedding. This \(P\) must equal \(P'\). Indeed a
second quadratic subfield would make \(D'/F\) biquadratic, and
every other quadratic intermediate has break \((l'+j')/2>j'\)
by the cross distances and transitivity of the different. This
contradicts \(j\le j'\). We can conjugate over \(F\) to align the
close pair with \(q_a\). The two distant factors each have grade
\(1+j\), giving
\begin{equation}\label{calc:133d}
\fitmath{.86\linewidth}{\partial(q_a(a'))\ge m+2 .}
\end{equation}
Start with the relative rank-two type produced from the first
quartic by \eqref{calc:130j}, including the unramified factor. By \eqref{calc:133d}
transport it over \(P\) to the second coefficient. Remove the
unramified factor from its field label. This gives an enhanced
input \(\Lambda'\) on the relative side of Proposition~\ref{calc:130} at that coefficient.
By \eqref{calc:130i} its quartic output has the determinant and scalar tests
of the original induction, hence those of the second quartic.
Compact quartic separation at this fixed coefficient identifies
the output with the second label. The fixed-coefficient inverse
\eqref{calc:130j} now identifies the relative labels. Thus the two Weil
outputs agree, allowing conjugation of \(P\).

\proofstep{2}{Recovery from arithmetic presentations}\hypertarget{proofstep:3971323}{} 

The quadratic field is intrinsic among the indicated inductions.
Suppose a second field \(P'/F\) of break \(j'\le j\) gives the
same representation, and suppose \(P'\ne P\). Write
\(\eta=\kappa_{P'/F}\circ N_{P/F}\). This is a nontrivial quadratic
character. It kills \(U_P^{j+1}\), since both the trace and the
norm of an increment of that grade lie in ground grade \(j+1\).
Induction from \(P'\) gives a self-twist, and restriction to \(P\)
therefore gives
\begin{equation}\label{calc:133e}
\fitmath{.86\linewidth}{V\eta\simeq V\qquad\text{or}\qquad
                 V\eta\simeq V^\sigma .}
\end{equation}
We use scalar-twist and automorphism compatibility of the local
rank-two correspondence. These also follow from its scalar
characterization since the raw character on \(P\) is invariant.
On the relative ordinary matrix group of grade \(m>2j\),
\(\eta\circ\det\) is trivial, by the determinant increment of
grade at least \(\lceil m/2\rceil>j\) over \(P\). Hence the
twisted type is still at exactly the same coefficient.
In the first case of \eqref{calc:133e}, fixed-coefficient separation gives
\(\eta\circ N_{D/P}=1\). This would make \(\eta\) the quadratic
character of \(D/P\), of break \(l\ge2j>j\). In the second case
the relative polynomials \(q_a,q_a^\sigma\) must agree in weight
\(m+2>2j+2\), contradicting \eqref{calc:133b}. This proves uniqueness of the
field. Restriction then determines \(V\) up to conjugation.

For two presentations of this relative rank-two class over the
same \(P\), align conjugates and apply relative intertwining to
get \eqref{calc:133d}. A root of \(q_a\) is closer to \(a'\) than grade \(1+j\)
since \(m>2j\). Thus both factors of \(q_a^\sigma(a')\) have grade
\(1+j\), proving \eqref{calc:133c} in the reverse direction. In particular
the quartic polynomial agreement suffices for ordinary transport
at grade \(n\). The two compact inverse types have identical central
characters and scalar factors by Proposition~\ref{calc:130}. After transport to the same
coefficient, compact separation identifies them. This proves both
independence assertions. The inverse identities now follow from
the fixed-label bijection of \eqref{calc:130j}.

\proofstep{3}{Lower scalar shifts and existence of enhanced labels}\hypertarget{proofstep:3973558}{} 

Let \(h<s/4\) be the height of a scalar character with ordinary
coefficient \(c\), taken zero in the tame or unramified case.
The ordinary quartic translate has raw coefficient \(\beta+c\).
On the relative side, if \(h\le j\) take unchanged coefficient
\(\beta\), since the pulled-back scalar kills \(U_P^{j+1}\).
If \(h>j\) take raw coefficient \(\beta+c+\Delta\) of \eqref{calc:130b}.
Indeed on the relative ordinary matrix group the determinant
increment has grade at least \(\lceil m/2\rceil>h-j/2\). Its
second coefficient is killed since \(m-2h>-j\). Thus the
rank-two twist has the indicated shifted type.

The two raw coefficients differ relatively by grade at least
\(s-4j\ge m\) in the first case, and at least
\(s-2h-2j\ge m-j\) in the second. For the corresponding
uniformizers the difference has one additional grade. Accordingly
the relative quadratic polynomial of one evaluated at the other
has grade at least
\(2+\min(2(m-j),m-j+l)\ \ge\ m+2.\)
Transport the relative translate to the coefficient \(\beta+c\)
before using \eqref{calc:130i}. Its compact quartic output and the original
quartic translate now have the same coefficient, central character
and all signed scalar tests by composition. Compact separation gives
equality. This proves consistency on the full scalar-twist orbits.

If \(n>4j\), any ordinary presentation with such a tower can be
made enhanced with the same quadratic intermediate. Apply the
one-step last-column pairing of \eqref{calc:116a} on grade \(n-j\). The old
discrepancy is additive by \(2(n-j)\ge n\) and \(2(n-j)>s-w\).
The two trace bounds used for \eqref{calc:133c} still hold. This supplies
a companion presentation ordinary on \(n-j\), with uniformizer
polynomial change of weight \(n+4>4j+4\). The same closest-pair
test gives the original \(P\) inside its field. The new wild
different is at least \(\min(w,n)\ge4j\), by differentiating the
polynomial in its valuation basis as in \eqref{calc:116b}. Thus the new
relative break is still at least \(2j\), as required.

Consequently the signed comparison of \eqref{calc:132a} also applies to these
classes and their scalar translates. A translated source may be
handled by moving the translating character to the test in both
tensor factors, subject to the test range in \eqref{calc:132a}.
\end{proof}

\begin{proposition}[Compatibility of the distance and quadratic-block constructions]\label{calcs:D2.13}
The conjugate-distance and enhanced quadratic-block constructions agree on their common compact and arithmetic isomorphism classes. Their union gives the determinant, scalar, and unramified quadratic comparison on the compact range \(w\le2\lfloor s/4\rfloor\), with \(s\ge5\) odd. Same-field ramified tests apply when the required block presentation is available.
\end{proposition}
\begin{proof}
Fix \(K,s\) as in Proposition~\ref{calc:131a}. Keep \(n=(s+1)/2\) and distinguish
arithmetic inducing fields from fields in relative compact labels.

First suppose that an arithmetic output of \eqref{eq:calculation-77},
\(Y=\Ind_{D/F}\theta\), also has an eligible block
presentation of Proposition~\ref{calc:130} over \(P\). Its quadratic self-twist
\(\kappa_{P/F}\) is trivial on the common separating subgroup
\(W_F^{(s-K)/4}\) of \eqref{eq:calculation-77}, because \(j<s/6<(s-K)/4\).
An intertwiner for that twist is therefore diagonal on the four
intrinsic lines. Restricting to the stabilizer of a line gives
\(\kappa_{P/F}|_{W_D}=1\), so \(P\subset D\). Restriction to \(P\)
then identifies the given block, up to conjugacy, with
\(V=\Ind_{D/P}\theta\). Let \(l_A\) be the break of
\(D/P\). We have
\begin{equation}\label{calc:134a}
\fitmath{.86\linewidth}{l_A\le K,\qquad l_A+2j=w\le2K,\qquad
                  S=s-2j>2K+l_A\ge3l_A .}
\end{equation}
We record the corresponding rank-two coefficient comparison
whenever \(P\subset D\) satisfies \eqref{calc:134a}. Choose the coefficient
\(\beta_A\) of \(\theta\) on its true arithmetic midpoint. Over
\(P\) at the additive character of conductor exponent one this
means \(c_A=\pi_P^j\beta_A\), since \(S-l_A=s-w\). Let \(c_N\)
be the compact coefficient of \(V\) in its relative
presentation. Write \(p_i,n_i\) for their relative traces and
norms over \(P\). When \(S\ge4l_A+1\) the rank-two common
coefficient theorem used in \eqref{calc:18} allows \(c_N=c_A\).
Otherwise use the rank-two estimates \eqref{calc:103c} over \(P\), which
give
\begin{equation}\label{calc:134b}
\fitmath{.86\linewidth}{v_P(p_N-p_A)\ge-l_A,\qquad
          v_P(n_N/n_A-1)\ge\lfloor S/4\rfloor+1 .}
\end{equation}
These estimates require only the rank-two comparison, with no
quartic test. In particular the relative compact break \(l_N\)
equals \(l_A\). Indeed \(\partial(c_i)=-S\) and
\(\partial(2c_i-p_i)=-S+l_i\) by normalization to a uniformizer.
The trace change has grade at least \(-2l_A>-S+l_A\).
If \(l_A<4e\) the trace itself has grade \(-S+l_A\) on both
sides. If \(l_A=4e\), its grade is strictly larger than
\(-S+4e\) by parity, so \(2c_i\) gives the claimed minimum.
Any other relative compact presentation of \(V\) has polynomial
agreement of weight \(m+2\), where \(m=(S+1)/2>l_A\), and so
the same relative break by differentiating in its normalized
valuation basis.

In particular if \(Y\) was in the block family, then \(l_A\ge2j\).
Conversely whenever \(P\subset D\) in \eqref{eq:calculation-77} has \(l_A\ge2j\),
the block \(V\) just constructed belongs to Proposition~\ref{calcs:D2.9}, since
\(4j\le w\le2K,\ s>4K\). We now compare the two compact inverses.

Put \(\beta_N=\pi_P^{-j}c_N\) and
\(a_i=\varpi_F^k\beta_i^\epsilon\), \(4k-\epsilon s=1\).
The relative quadratic polynomials of \(a_A,a_N\) over \(P\)
agree to weight at least \(2+D_*\), where
\begin{equation}\label{calc:134c}
\fitmath{.86\linewidth}{D_*=\min\!\big(S-2l_A,\ 2\lfloor S/4\rfloor+2\big)
                                     \ge n-2j>2j .}
\end{equation}
For the first inequality use \(s>4l_A,\ m=n-j\); the last
uses \(n>2K\ge4j\). To verify the weight, write
\(a_i=\lambda c_i^\epsilon\) with a common scalar of grade
\(1+\epsilon S\). For \(\epsilon=1\), \eqref{calc:134b} gives the bound
directly. For \(\epsilon=-1\), use the traces \(p_i/n_i\)
and norms \(1/n_i\) and \(\partial(p_i)\ge-S+l_A\).
More explicitly, the change in \(p_i/n_i\) due to the
denominator has grade at least
\(S+l_A+2\lfloor S/4\rfloor+2\), and the numerator change
gives at least \(2S-2l_A\). Multiplication by \(\lambda\)
adds \(1-S\) and the linear monomial adds one. The constant
coefficient \(\lambda^2/n_i\) changes in grade at least
\(2+2\lfloor S/4\rfloor+2\).
At the common coefficient the agreement is exact.

Consequently a root of the arithmetic relative polynomial is
closer to \(a_N\) than grade \(1+j\). Both factors from the
conjugate relative polynomial have grade \(1+j\) by \eqref{calc:133b}.
Thus the absolute quartic polynomials agree to weight at least
\(4+D_*+2j\ge n+4\). Power-basis transport gives the two compact
inverses at the same coefficient. Their central characters and
all signed scalar factors agree by construction. Compact separation
identifies them. This proves compatibility on the arithmetic
intersection without equating the two quartic fields.

Conversely suppose a compact class admits both constructions.
Choose the \eqref{eq:calculation-77} inverse presentation at its true arithmetic
coefficient, and compare it with the enhanced presentation of
Proposition~\ref{calcs:D2.9}. The common-chain bound gives weight \(n+4\) and the same
wild different \(w\), since \(n>2K\ge w\). On the block side
\(w=l+2j\ge4j\). Thus \(n>4j\) and the close-pair argument
following \eqref{calc:133c} puts the block field \(P\) inside the \eqref{eq:calculation-77}
defining field. Its relative break there equals \(l\) by the
common \(w\). The preceding argument now constructs an eligible
relative block for this arithmetic output with the original
compact inverse. Uniqueness on block classes gives equality in
the other direction too.

\proofstep{1}{Defining fields with wild different at most \(2K\)}\hypertarget{proofstep:3981298}{} 

For odd \(s>4K\), \(1\le K\le4e\), the compact family of
all ordinary quartic presentations of \(w\le2K\) therefore
has a bijection preserving determinants, all signed scalar tests
and unramified quadratic inducing tests, including scalar-twist
orbits. Its arithmetic family is the disjoint union of

\noindent\(\bullet\)\enspace the character inductions of Proposition~\ref{calc:131a},

\noindent\(\bullet\)\enspace the block inductions of Proposition~\ref{calc:130} whose relative compact defining
  quadratic has break \(l>K\) and \(l+2j\le2K\).

Indeed a missing compact field has a unique closest-pair partition
because the largest increment exceeds \(K\) and \(w\le2K\).
Its stabilizer gives a quadratic intermediate \(P\) with
\(l=\max b_{ij}>K,\ 2j=w-l<K\). Thus \(l>2j,\ s>6j\) and
\(n>4j\). The enhancement just proved gives the required block
presentation, preserving \(w\) since \(n>w\). Conversely the
relative inverse of a listed block has precisely such an enhanced
quartic. The two arithmetic families cannot meet by \eqref{calc:134a}--\eqref{calc:134b}.
Likewise on the compact side \eqref{calc:131b} and the weight \(n+4\)
preserve the distance condition. This proves the assertion.
For \(K=3e\) it covers all ordinary defining quartics with
\(w\le6e\) at odd \(s>12e\). It makes no exhaustion claim for
arithmetic parameters outside the two displayed families.

Taking \(K=\min(4e,\lfloor s/4\rfloor)\) and using \(w\le8e\),
we obtain the equivalent compact range for the determinant,
scalar and unramified assertions. For odd \(s\) it is given by
\begin{equation}\label{calc:134d}
\fitmath{.86\linewidth}{w\le2\lfloor s/4\rfloor,\qquad s\ge5.}
\end{equation}
The same-field tests of \eqref{calc:132a} apply whenever their quadratic block
presentation is available.
\end{proof}

\begin{proposition}[Quadratic self-twists between the scalar bounds]\label{calcs:D2.14}\label{calc:135b}
Let \(12e<s<16e\) be odd. A compact quartic class with \(w>6e\) has exactly one nontrivial quadratic self-twist, supplied by the unique quadratic subfield of its adapted presentation. Its first and relative breaks satisfy \(e<j\le2e\) and \(l>6e-2j\). A self-twist of maximal break \(2e\) is impossible when \(w\le4e\).
\end{proposition}
\begin{proof}
Let \(12e<s<16e\) be odd and let \((D,\beta,\Lambda)\) present a compact
quartic \(\Pi\). Put
\begin{equation}\label{calc:135a}
\fitmath{.86\linewidth}{m=(s+1)/2,\qquad M=m-2e,\qquad n=s-8e,\qquad G=16e-s.}
\end{equation}
Thus \(0<G<4e,\ n\ge M>4e\). To study the unique twist for
\(w>6e\) we first make the label ordinary on \(U_D^M\) by the
companion move below.

For every \(w\) we also give a criterion for a prescribed twist
  \(\kappa\) of maximal break \(2e\), with field \(H\). At \(w\le4e\)
  it is impossible. Otherwise make the same companion move and use
  the resulting \(D,\beta,w\). If \(H\subset D\), the necessary and
  sufficient condition is \(2\operatorname{break}(D/H)>G\).
  If \(H\not\subset D\), the necessary and sufficient conditions
  are the existence of \(D/R/F\) as follows and the displayed
  character equality. Write \(i\) for the break of \(R/F\),
  \(\ell\) for that of \(D/R\), \(a\) for an ordinary coefficient
  of \(\kappa\), \(\kappa_D=\kappa\circ N_{D/F}\), \(Y=N_{D/R}\).
  Then
\begin{equation}\label{eq:calculation-78}
\fitmath{.86\linewidth}{\begin{gathered}
  i<2e,\quad 2i<G,\quad \ell=4e-i,\qquad
  Q=G-2i=\Sw\kappa_D,\\
  \kappa_D(x)=\psi_R\left(-a^2\,bc/Y(x)\right)
               \quad(x=b+c\beta\in D^\times,\ b,c\in R).
 \end{gathered}}
\end{equation}
Here \(\psi_R=\psi_F\circ\Tr_{R/F}\).
In the case of \eqref{eq:calculation-78} the scalar and unramified comparisons of \eqref{calc:134d}
produce induction from the biquadratic field \(RH\).

\proofstep{1}{A common scalar quotient}\hypertarget{proofstep:3985410}{} 

Allow any ramified quadratic \(\kappa\) of break \(B\le2e\),
\(v_Fa=-B\). For a scalar \(\chi\) of Swan \(h>0\) take an ordinary
coefficient \(t\) of valuation \(-h\), and take \(t=0\) for tame or
unramified tests. The twisted presentation is
\((D,\beta+a,\Lambda\kappa_D)\). Indeed the matrix determinant twist
on grade \(m\) is linear at \(a\), since \(\lceil m/4\rceil>e\)
and \(\lceil2m/4\rceil>2e\). We use the two source formulas with the
same test, so that even cancellation in \(\kappa\chi\) is harmless.
Put \(x_t=a/(\beta+t)\). The upper scalar reference cancels, giving
\begin{equation}\label{calc:135c}
\fitmath{.86\linewidth}{r_t=\frac{w_F(\Pi\kappa\chi)}{w_F(\Pi\chi)}
 =\frac{\psi_D(a)}
 {\Lambda(1+x_t)\chi(N_{D/F}(1+x_t))\kappa_D(\beta+t+a)} .}
\end{equation}
First suppose \(B=2e\) and there is a self-twist. We claim
\(\Sw\kappa_D\le G\) on the original presentation.
For \(d=s-4h>G\), \(v_D(x_t-x_0)\ge n+d\ge m\) and
\(2n-4h=d-G>0\). Thus every higher norm minor is killed and
the trace is ordinary. In \(r_t/r_0\) the additive remainder up
to sign is \(t x_t x_0/(1+x_0)\), also of positive grade, leaving
\(\kappa_D(1+t/(\beta+a))=1\). For \(d=4h-s>G\),
\(v_Dx_t=4h-8e>8e\) and \(2v_Dx_t-4h=d-G>0\), so
\((\beta+t)x_t=a\) leaves \(\kappa_D(1+\beta/t)=1\).
The character kills \(U_D^{8e}\) by the original norm bound.
If its break were above \(G\), it would therefore be odd by the
quadratic break rule. The probes just tested realize every leading
residue at every such odd grade, since the two odd classes modulo
four occur and every ordinary scalar coefficient is available.

For a primitive defining field the last normal-closure break is
\(w/3<2e\), so \(\Sw\kappa_D=8e-w\) by upper numbering.
For a quadratic tower of first break \(i<2e\), the pullback to
the intermediate field has break \(J=4e-i\). If the relative break
\(\ell<J\) the next pullback has break \(2J-\ell=8e-w\).
Otherwise \(w=2i+\ell>4e\), also automatic at first break \(2e\).
The claim therefore excludes \(w\le4e\).

For every \(w>4e\) apply \eqref{calc:116b}--\eqref{calc:116e} at shift \(2e\).
The old discrepancy on grade \(M\) is additive because \(2M\ge m\)
and \(2M\ge s+1-w\). The error has grade at least \(1-m+2M>0\).
These statements require only the ordinary law at \(m\).
The last-column pairing has kernel of grade \(m+2e+4\), and
the derivative estimate gives \(w_{\rm new}\ge\min(w,m)\).
Thus both strict thresholds \(4e,6e\) are preserved if satisfied.
Relabel the adapted field, coefficient and label \(D,\beta,\Lambda\).

Now put \(\lambda=\max(s,4h)\), \(d=|4h-s|\) and
\(E(y)=e_{2,D/F}(y)\). At every \(B\le2e\) the exact quotient becomes
\begin{equation}\label{calc:135d}
\fitmath{.86\linewidth}{r_t=\kappa_D(\beta+t)^{-1}
       \psi_F\left(-t a^2\frac{E(\beta+t)}{N_{D/F}(\beta+t)}\right),
 \qquad r_0=\kappa_D(\beta)^{-1}.}
\end{equation}
Indeed \(v_Dx_t=\lambda-4B\ge n\ge M\), and \(\kappa_D\) kills
this grade since \(v_Dx_t+w>8e,\ 2v_Dx_t>8e\).
The trace and second minor reach the ordinary range since
\(v_Dx_t+w>2h,\ 2v_Dx_t>2h\). The other two vanish since
\(s>12e\). We use \(E(y^{-1})=E(y)/N_{D/F}y\).
If \(v_D E(y)\ge 2v_Dy+g\), the argument in the phase has
quartic grade at least \(s+d-8B+g\). Thus a positive break of
\(\kappa_D\) in a self-twist must satisfy
\begin{equation}\label{calc:135e}
\fitmath{.86\linewidth}{\Sw\kappa_D\le8B-s-g .}
\end{equation}
This follows again by testing the last odd grade. If the phase is
always one, \(r_0=1\) also excludes an unramified nontrivial pullback
since \(v_D\beta\) is odd.

Conversely all \(r_t=1\) imply an actual self-twist in \eqref{calc:135d}.
For the associated uniformizers \(u=\varpi_F^k\beta^\epsilon\)
and \(u'=\varpi_F^k(\beta+a)^\epsilon\) one has
\(v_Dp_u(u')\ge4+\min(n+w,2n)\ge m+4 .\)
In fact \(v_D(u'-u)\ge1+n\), the derivative has grade \(3+w\)
and the higher Hasse derivatives have grades at least \(4-i\).
Transport \eqref{calc:111b} puts the two classes at the same coefficient.
Their centres agree since \(\kappa^4=1\), so compact separation
by the scalar tests proves the assertion.

\proofstep{2}{The unique field for large different}\hypertarget{proofstep:3989575}{} 

For a tower of breaks \(i,\ell\) in that order write \(Y=N_{D/R}\).
Grouping the six products in pairs gives
\begin{equation}\label{calc:135f}
\fitmath{.86\linewidth}{E(y)=\Tr_{R/F}Y(y)
             +N_{R/F}(\Tr_{D/R}y).}
\end{equation}
Applying the two trace ideals to this identity shows that we
may take \(g=2\min(i,\ell)\) in \eqref{calc:135e}.
For \(w>6e\) the field is a tower, since
primitive defining quartics have \(w<6e\). Any first and second
breaks \(j,l\) then satisfy \(j>e,\ l>6e-2j\ge2e\) by \(l\le4e\).
There is only one intermediate \(P\). In the biquadratic case
the three increments would be \(j,j,l\) with last upper break
\((l+j)/2>2e\), impossible for quadratic ground characters.
For \(B\le j\), \eqref{calc:135f} makes \eqref{calc:135d} simply
\(\kappa_D(\beta+t)^{-1}\) since \(s>6j\).
Thus the twist occurs precisely for \(\kappa=\omega_{P/F}\).
For \(B>j\), the pullback to \(P\) has break \(2B-j<l\),
and so does the further pullback to \(D\). This exceeds
\(8B-s-2j\) since \(s>6B\), contradicting \eqref{calc:135e}.
The unramified quadratic is excluded by the standard factor,
since \(\beta\) has odd valuation. This proves the first assertion.

In particular \(w>2\lfloor s/4\rfloor\) is preserved by the
companion move since \(m>2\lfloor s/4\rfloor\). The resulting
label is enhanced at \(m-j\). If \(l\ge2j\), the results from Proposition~\ref{calcs:D2.9} through Proposition~\ref{calcs:D2.12} already apply. If \(l<2j\), this inequality and the value of \(l\) are
intrinsic among enhanced presentations with \(w>6e\) in this
range. In fact the field \(P\) is fixed by the self-twist, and
\eqref{calc:133c} uses only the enhanced ordinary law. At weight \(m+j+4\)
it preserves \(w\) whenever \(w<4j<m+j\).

\proofstep{3}{The remaining maximal twists}\hypertarget{proofstep:3991370}{} 

Take \(B=2e\). In \eqref{calc:135e} one can always take \(g=w-4e\),
by \(2E(y)=(\Tr y)^2-\Tr(y^2)\).
The bound is \(G+4e-w<8e-w\). This excludes primitive defining
fields and first break \(i<2e\) with \(\ell<J=4e-i\) as before.
If \(\ell>J\), the pullback has break \(J\), whereas
\(G+4e-w<G-i<J\).

For first break \(2e\) and \(\ell\ge2e\), \eqref{calc:135f} kills the
phase in \eqref{calc:135d}. Thus the precise condition is \(H\subset D\).
For first break \(2e\) and \(\ell<2e\), the character of \(D/R\)
is a pullback from \(F\). Indeed inclusion gives
\(W_R/W_R^{\ell+}\simeq W_F/W_F^{\ell+}\) since the
Herbrand function is the identity through \(2e\) and
\(W_F^{\ell+}\) still maps onto \(\Gal(R/F)\).
The character therefore extends with the same order and
break. Thus \(D\) is biquadratic and has another
first field of break \(\ell\). We use that first field instead.

It remains to take \(i<2e,\ \ell=4e-i\). In \eqref{calc:135f} the second
term gives zero phase since \(2\ell>G\), leaving
\(\psi_R(-t a^2/Y(\beta+t))\). If \(2i>G\) the latter is
always one, giving exactly \(H\subset D\). If this holds, then
\(\operatorname{break}(D/H)=w-4e=i\).
For \(2i<G\) put \(Q=G-2i\). At the lower height \(4h=s-Q\)
(an integer height since \(i,s\) are odd and \(G=16e-s\)),
\(\Tr_{R/F}(1/Y(\beta+t))\) has exact ground
valuation \((s+i)/2\) by the consecutive trace ideals at
\(s,s+1\). Its leading digit is independent of \(t\) since
\(Y(\beta+t)/Y(\beta)\in U_R^1\). Thus the phase on $t\in\pp_F^{-h}$ is a nontrivial
additive character of $\pp_F^{-h}/\pp_F^{1-h}$.
In particular some $t$ of exact height $h$ gives a different
phase from $t=0$, also for a residue field of order two.
A self-twist now
requires break exactly \(Q\) by \eqref{calc:135e}, excluding \(H\subset D\).

To verify the identity in \eqref{eq:calculation-78}, put
\(\mathcal F(b+c\beta)=bc/Y(b+c\beta)\),
\(p=\Tr_{D/R}\beta\), \(A=Y(\beta)\).
The numerator of \(\mathcal F(xx')-\mathcal F(x)-\mathcal F(x')\)
over \(Y(x)Y(x')\), with primes on the second pair of coefficients, is
\(-pbb'cc'-pAc^2(c')^2-2Acc'(bc'+b'c).\)
The first two divided terms have \(R\)-grade at least
\((s+\ell)/2\), the last at least \(2e+s/2\). Indeed
\(v_R(c^2/Y(x))\ge s,\ v_R(b^2/Y(x))\ge0\) by parity.
After multiplication by \(a^2\) all grades exceed \(-i\)
since \(\ell+2i>G,\ 4e>G\). Thus the phase is multiplicative.
It is one on \(R^\times\), at \(\beta\), and on \(U_D^{Q+1}\)
since \(v_Rc\ge(s+Q+1)/2\) on this last group.
At \(\beta+t\) it gives the remaining phase of \eqref{calc:135d}.
The two odd progressions and the products giving the even grades
as in \eqref{calc:107q} now prove \eqref{eq:calculation-78} on all of \(D^\times\). Conversely
that identity gives every \(r_t=1\), proving sufficiency.

\proofstep{4}{Recovering the arithmetic field from self-twists}\hypertarget{proofstep:3994161}{} We now consider the arithmetic field in \eqref{eq:calculation-78}.

Here \(w=4e+i<6e\). The adapted quartic also has self-twist
\(\omega_{R/F}\), since \(B=i\) in \eqref{calc:135d} has zero phase
by \eqref{calc:135f} and \(s>6i\). Thus the scalar-twist equivariance
of \eqref{calc:134d} gives both self-twists on the arithmetic side.

If \(\ell\le3e\), Proposition~\ref{calc:131a} with \(K=3e\) applies since the
increments are \(i,i,\ell\). Both characters kill the common
separating subgroup \(W_F^{(s-3e)/4}\). Each intertwiner preserves
the four intrinsic lines and hence forces the corresponding
character to be trivial on their stabilizers. The arithmetic
field is therefore \(RH\).

If \(\ell>3e\), then \(i<e\) and \(\ell>2i\), so we may use
the block part of Proposition~\ref{calcs:D2.13} with \(K=3e\).
Indeed \(\ell>K,\ w=\ell+2i<2K\) and \(s>4K\).
The given label on \(U_D^{m-2e}\) is already ordinary on
\(U_D^{m-i}\), so Proposition~\ref{calc:130} applies over \(R\)
at this very coefficient. Write the output as
\(\Ind_{R/F}V\), with relative coefficient
\(C=\pi_R^i\beta\), \(S=s-2i\) and \(m_R=m-i\).
Let \(\eta=\kappa\circ N_{R/F}\), of break \(\ell\).
Restriction to \(R\) gives \(V\eta\simeq V\) or \(V^\sigma\).
The relative compact coefficient of \(V\eta\) can be taken to be
\(C+A'\) with \(v_RA'=-\ell\). Indeed \(m_R>\ell\) suffices
for this ordinary determinant twist. The displacement has relative
grade \(S-2\ell=n\). The normalized quadratic polynomial therefore
changes by weight at least
\(2+\min(n+\ell,2n)\ge 2+m_R .\)
This uses \(m-n=(G+1)/2\le2e<\ell\).
The conjugate polynomial has evaluation grade \(2+2i<2+m_R\)
by \eqref{calc:133b}. Hence \(V\eta\not\simeq V^\sigma\) by relative
intertwining and twist compatibility in degree two.
Thus \(V\eta\simeq V\). Its intertwiner, scaled to square one,
has two lines interchanged outside \(W_{RH}\). This gives induction
from a character of \(RH\) in the second case as well.
The signed comparisons here are those of \eqref{calc:134d}. No conclusion
for the remaining rank-two tests follows just from the self-twists.
\end{proof}

\subsection{Quadratic refinement and the lower comparison}

\begin{proposition}[Quadratic refinement below twice the first break]\label{calcs:D2.15}
Suppose \(s\) is odd and
\begin{equation}\label{calc:136a}
\fitmath{.86\linewidth}{s>6j,\qquad j<l<2j.}
\end{equation}
The enhanced quadratic-block construction of
Proposition~\ref{calc:130} extends to this range, including the
signed scalar factors, unramified quadratic tests and inverse at
fixed label. The supplementary quadratic refinement supplies the
required character law.
\end{proposition}
\begin{proof}
In particular this handles the indicated range \(s>12e,\ w>2\lfloor s/4\rfloor,\ l<2j\), since \(w=2j+l\) and \(j\le2e\) then give \(l>j\). As in Proposition~\ref{calcs:D2.9}, we write \(p=\Tr_{D/P}\beta,\ A=N_{D/P}\beta,\ m=(s+1)/2-j,\ R=m-j,\ w=2j+l\), and write \(\partial=4v_F\) on every extension. Thus \(\partial\) restricts to \(v_D\) on \(D\) and \(2v_P\) on \(P\). The raw characters kill grades \(v_D>-w\), \(v_P>-j\). We use \(\bar\beta=p-\beta\).

Start with an enhanced field label \(\Lambda'\), and take the genuine relative rank-two type with that label times the prescribed unramified sign. Define
\(L(z)=\Lambda'(1+z)\psi_D(-\beta z)\qquad(v_Dz\ge R).\)
It is one in grade \(m\), constant on cosets of that grade
by \(R+m-s+w=1+l-j>0\), and
\begin{equation}\label{calc:136b}
\fitmath{.86\linewidth}{L(z+z')=L(z)L(z')\psi_D(-\beta zz').}
\end{equation}
Indeed \(2R\ge m\), and \(-s+3R+w>0\) since \(s>6j,\ l>j\). We apply the enhanced law to \(1+zz'/(1+z+z')\).

\proofstep{1}{The precise displaced phase}\hypertarget{proofstep:3997690}{} 

Take the same \(d,D_0,\Delta,c'=c+\Delta\) as \eqref{calc:130b}--\eqref{calc:130c}, \(h=-v_Fc>j,\ k=|4h-s|\). Write
\begin{equation*}
\fitmath{.86\linewidth}{N_c=A+pc+c^2,\quad z=\frac{\Delta}{\beta+c},\quad
 Z_c=\frac{\Delta}{N_c},\quad W_c=\frac{c\Delta}{N_c},
 \qquad z=\bar\beta Z_c+W_c.}
\end{equation*}
We have \(v_D z\ge(s+k)/2-2j\ge R\), and each of \(\bar\beta Z_c,W_c\) separately has the same lower bound by parity. Take a quartic label \(\Lambda\) differing from \(\Lambda'\) by a character \(\rho=\Lambda'/\Lambda\) trivial on \(F^\times,\beta,U_D^{2j}\). Only these normalizations are needed here. The change from the normalized character of \(P\) to its raw trace character cancels the full scalar value at the normalizing element, even if the labels differ on \(P^\times\).

Let \(T(x),n(x),\operatorname{pr}_P\) be as in \eqref{calc:130h}, and put \(C_*=D_0^2\beta^2/P'_\beta(\beta)\). The exact ratio of induced scalar root to compact scalar root is
\begin{equation}\label{calc:136d}
\fitmath{.86\linewidth}{\rho(\beta+c)^{-1} L(z)^{-1}
 \psi_P\!\left(-D_0\operatorname{pr}_P(T(\beta+c)-n(\beta+c))\right)
 \psi_D(-C_*T(\beta+c)).}
\end{equation}
The last two phases are characters of \(x=\beta+c\) trivial on \(F^\times,\beta,U_D^{2j}\). Indeed \(T\) is additive modulo grade \(w\) by the weighted product rule of \eqref{calc:130h}, and \(T(U_D^{2j})\) has grade at least \(2j+1\) because the leading monomial has even exponent. Projection preserves valuation. Also \(\partial C_*=s-8j-w\) and \(s>6j\). At \(\beta\), polynomial interpolation gives \(\Tr_{D/F}C_*=0\). The first phase uses precision \(2j+1\) and kills \(F^\times\) directly. These facts do not require \eqref{calc:130h}'s stronger assertion on \(P^\times\).

For \eqref{calc:136d} begin with \eqref{calc:130d}. The relative trace and norm of its \(y\) are in the ordinary range of \(\chi_P\) since \(v_Dy\ge2h-2j+k\), \(v_P\Tr_{D/P}y\ge(v_Dy+l)/2>h-j/2\), and \(v_Dy>h-j/2\). Below the transition retain the previously discarded term \(-\Delta\Tr_{D/P}z\). Together with the relative norm term the two respective arguments in the raw \(P\)-character are
\begin{equation*}
\fitmath{.86\linewidth}{-\Delta^2(p+2c+c')/N_c\quad\text{below},\qquad
 -A\Delta^2/(c'N_c)\quad\text{above}.}
\end{equation*}
Since \(v_P(pc/(A+c^2))\ge(l+k)/2\), the lower argument is congruent to
\begin{equation*}
\fitmath{.987\linewidth}{-D_0(1-A/N_c)-D_0c\Delta/N_c
                           \pmod{\pp_P^{1-j}}.}
\end{equation*}
Here \(\Delta^2/(D_0c)\) agrees with one through relative order \(j\), and the omitted \(2c\) gains \(2e\ge j\). The sign of the first term is immaterial, since \(v_P(1-A/N_c)>0\). Above, expanding \(c/c'\) to first order, the corresponding expression is
\(-D_0 A/N_c-D_0c\Delta/N_c+D_0\Delta/c.\)
The quadratic error gains \(2(h-j)>j\), and the missing term \(D_0p\Delta/N_c\) gains \((l+k)/2+h-j>j\) relative to \(D_0\). As in \eqref{calc:130f}, the last term cancels the ground permutation phase. The common middle term gives \(\psi_F(-D_0^2c^3/P_\beta(-c))\) by \eqref{calc:130b} at \(D_0c/N_c\), whose grade is \(2h-2j\) above and \(2h-2j+k\) below. This is the last phase of \eqref{calc:136d} by partial fractions. Finally \(\operatorname{pr}_P(T(\beta+c))=A/N_c\) exactly, and \(n=1,0\) respectively. This establishes \eqref{calc:136d}.

When \(0<h\le j\), the comparison is unchanged. Indeed \(s-4h\ge m\), and the trace and higher norm terms have order above \(h\) by \(w>3j,\ s>6j\). The relative ordinary group sees no determinant twist since \(m>2j\). Both sides give the same standard root times \(\chi(N_D\beta)^{-1}\), also valid for tame and unramified twists.

\proofstep{2}{Scalar endpoint relations for both polar terms}\hypertarget{proofstep:4001451}{} 

We prove that \(L(z)\) at \(x=\beta+c,\ h>j\) gives a character of \(D^\times\) trivial on \(F^\times,\beta,U_D^{2j}\). These arguments together generate the quotient by the same odd- and even-grade generation as in \eqref{calc:107a}. It suffices to check a relation
\begin{equation}\label{calc:136f}
\fitmath{.86\linewidth}{f(\beta)\in F^\times U_D^{2j},\qquad
           f(X)=X^{m_0}\prod_i(X+c_i)^{m_i},\qquad m_i\in\mathbf Z .}
\end{equation}
For the \(X\)-factor take \(c_0=0,\ z_0=Z_0=W_0=0\). A sum over pairs below uses \(\binom{m_i}{2}\) for equal indices and \(m_i m_k\) for different indices. We use \(e_d\) on such lists in the sense of the coefficient of \(U^d\) in \(\prod_i(1+b_iU)^{m_i}\).

Choose \(y^2=A\) in a finite extension. Since \(\beta^2-A=p\beta-2A\) has relative \(\partial\)-grade at least \(l\), one has \(\partial(y-\beta)\ge-s+l/2\). In fact if the relative difference had grade below \(l/2<\partial(2)\), its square would give the leading grade of \(y^2/\beta^2-1\). Set \(t_i=y/(y+c_i)\). Then
\begin{equation}\label{calc:136g}
\fitmath{.86\linewidth}{\partial e_d(t_i)\ge2j\qquad (d=1,2,3).}
\end{equation}
To prove this, write \(f=B/C\) as a quotient of finite products. Measure polynomial weights with \(X\) of grade \(-s\). Since every \(c_i\) has grade different from \(-s\), the weights of \(B,C\) equal their evaluation grades at either \(\beta\) or \(y\). Choose \(b\in F^\times\) with \(f(\beta)/b\in U_D^{2j}\), and write \(B-bC=P_\beta V+E,\ \deg E<4\). If \(b_0\) is the weight of \(B\), then \(V\) has weight at least \(b_0+4s\) by monic division, and the valuation basis gives \(E\) weight at least \(b_0+2j\). The coefficients through degree three of \(P_\beta(y(1+U))\) have grades at least \(-4s+2j\). Indeed at \(\beta\) the positive Hasse coefficients of orders \(1,2,3\) have relative grades at least \(w,2j,2j\), respectively. For order two use the three conjugate increments \(l,j,j\). For order three use the trace coefficient and \(v_D4\ge2j\). The increments follow from the two-step different and \(l>j\), since the two cross increments sum to \(2j\) and unequal cross increments would have minimum \(l>j\) by ultrametricity. On substitution of \(y-\beta\), the fourth-power constant contribution gains \(2l>2j\), and the intermediate binomial terms gain \(\partial(2)\ge2j\). Thus \(f(y(1+U))/f(y)\) is one through degree three modulo grade \(2j\). Its coefficients are precisely those of \eqref{calc:136g}.

Put
\(b_i=A Z_i^2+W_i^2,\qquad r=s-4j .\)
The pivotal square identity is
\begin{equation}\label{calc:136h}
\fitmath{.86\linewidth}{b_i\equiv\frac{D_0}{y}(t_i-t_i^2)
                  \pmod{\partial\ge r+2j},\qquad
                         \partial b_i\ge r.}
\end{equation}
Indeed \(b_i=\Delta_i^2(A+c_i^2)/N_{c_i}^2\). Replacing \(\Delta_i^2\) by \(D_0 c_i\) gains \(2j\) in the indicated grades. Replacing \(N_{c_i}^2\) by \((A+c_i^2)^2\) gains at least \(2j\), since the relative grade of \(pc_i\) is at least \(l+k_i\). The replacement of \(A+c_i^2\) by \((y+c_i)^2\) gains \(\partial(2)\ge2j\). This gives \eqref{calc:136h} and includes \(t_0=1\).

Modulo two, for signed multiplicities as well,
\begin{equation*}
\fitmath{.987\linewidth}{e_1(t-t^2)=e_1+e_1^2,\qquad
 e_2(t-t^2)=(1+e_1)e_2+e_2^2+e_3,\qquad e_a=e_a(t).}
\end{equation*}
These polynomial identities follow from the pair expansion, or by replacing each multiplicity by a nonnegative one congruent modulo four in the series through degree three. Therefore \eqref{calc:136g}--\eqref{calc:136h} give
\begin{equation}\label{calc:136i}
\fitmath{.86\linewidth}{\partial e_1(b)\ge r+2j,\qquad
       \partial e_2(b)\ge 2r+2j.}
\end{equation}
In the first estimate replace the sum of squares by the square of the sum. Terms with a factor two have the required extra precision since each \(\partial(\bar\beta Z_i),\partial W_i\ge R\) and \(\partial(2)\ge2j\). The two terms \(A(\sum m_iZ_i)^2,\ (\sum m_iW_i)^2\) have different parity in \(P\), so each has \(\partial\)-grade at least \(r+2j=2m-1\). Their grades are even and hence at least \(2m\). This proves
\begin{equation}\label{calc:136j}
\fitmath{.86\linewidth}{\partial\sum_i m_i z_i\ge m.}
\end{equation}
For the second coefficient put
\begin{equation*}
\fitmath{.987\linewidth}{V=\sum_{\rm pairs}(A Z_i Z_k+W_iW_k),\qquad
 U=\sum_{\rm pairs}(Z_iW_k+Z_kW_i).}
\end{equation*}
The square of the dot product gives
\begin{equation*}
\fitmath{.987\linewidth}{e_2(b)\equiv V^2+A U^2
                       \pmod{\partial\ge2r+2j}.}
\end{equation*}
Again every mixed error has a factor two and signed multiplicities can be squared at this precision. By the distinct parities in \(P\), \(v_P V\ge(s-3j)/2\). The cross polar is controlled by the exact identity
\begin{equation*}
\fitmath{.987\linewidth}{\Tr_{D/P}(\beta z_i z_k)
           =p(A Z_iZ_k+W_iW_k)+2A(Z_iW_k+Z_kW_i).}
\end{equation*}
In particular \(v_P(pV)\ge(l-3j)/2>-j\). Also \(v_P(2A U)\ge2e+(s-3j)/2-s/2=2e-3j/2>-j\). Consequently
\begin{equation}\label{calc:136k}
\fitmath{.86\linewidth}{\psi_D\left(\beta\sum_{\rm pairs}z_i z_k\right)=1 .}
\end{equation}
Now \eqref{calc:136b}, \eqref{calc:136j} and \eqref{calc:136k} give \(\prod_i L(z_i)^{m_i}=1\), including all inverse factors. This proves the desired character assertion. This argument does not discard the quadratic character of an individual shift.

\proofstep{3}{Inversion and the unramified lift}\hypertarget{proofstep:4006892}{} 

We use \eqref{calc:136d} without its \(\rho^{-1}\) factor as the correction \(\mathcal M(\Lambda')\), trivial on \(F^\times,\beta,U_D^{2j}\). The iteration \eqref{calc:130j} is still a strict contraction. Indeed if a label change \(\delta\) kills \(U_D^L,\ R<L\le2j\), it is additive on grade \(R\) since \(2R\ge2j\). Write \(\delta(1+z)=\psi_D(a z)\) with \(v_Da\ge1-w-L\). The change of \eqref{calc:136d}'s correction at an endpoint is exactly \(\psi_D(-az)\). In \eqref{calc:130e}--\eqref{calc:130g} this gives
\begin{equation*}
\fitmath{.987\linewidth}{\psi_F\!\left(-\frac{N_{P/F}(B_0)c+N_{P/F}(B_1)c^3}
                       {P_\beta(-c)}\right),
 \qquad B_0=\Tr_{D/P}(a\bar\beta),\quad
 B_1=\Tr_{D/P}a .}
\end{equation*}
For clarity the common denominator in \(\Tr_{D/P}(a/(\beta+c))\) is \(N_c\) exactly, so no \(pc\) removal is used. The bounds \(2v_PB_0\ge1-2j-L-s,\ 2v_PB_1\ge1-2j-L\) imply that each of the two terms in this trace has valuation at least \(h+(1+k-2j)/4+(m-L)/2\). Thus \eqref{calc:130b} applies, and the mixed product in the ground norm is killed by the extra trace gain \(j/2\). The numerator is represented by the second phase of \eqref{calc:130i} with no \(D_0^2\) term and coefficient grade at least \(1-2j-w+2(m-L)\). This phase kills \(U_D^{L-1}\) since \(2m-2j-L>0\). For changes killing \(U_D^R\) the corrections agree exactly. Hence \eqref{calc:130j} gives the inverse on enhanced labels, preserving the ground restriction and the value at \(\beta\).

Over an unramified quadratic extension \(K/F\), the linear and projection terms in \eqref{calc:136d} commute with the norm by the original trace and product rule. We use the same representative \(d\) and compatible choices for \eqref{calc:130b} as there. For the quadratic term let \(z\) be the shift of a lifted endpoint and let \(z'\) be its conjugate under \(K/F\). The true norm lift satisfies
\begin{equation}\label{calc:136l}
\fitmath{.86\linewidth}{L_K(z)=L(z+z')\psi_D(\beta zz').}
\end{equation}
Indeed \(v_D(zz')\ge2R\ge m\) and the inverse denominator in evaluating \(1+zz'/(1+z+z')\) costs an error of grade at least \(3R-s>-w\). The unramified sign is trivial on units. To compare \eqref{calc:136l} with the original character, write the norm of the lifted endpoint as a product of ground endpoints modulo \(F^\times U_D^{2j}\), and compare the two lists. The relation \eqref{calc:136f} has coefficients in \(F\) since the two added factors are conjugate. The proof of \eqref{calc:136g}--\eqref{calc:136k} applies unchanged to that combined list over the unramified extension: the two parities over \(P K\) persist and the numerator and denominator of the conjugate product are ground polynomials. The sums and pair sums for this signed relation are invariant, so \eqref{calc:136k} applies using the ground trace on their values. Thus the sums agree modulo grade \(m\) and the two pair phases agree. For the latter assertion, subtract the two lists with signed multiplicities; the difference of the two pair sums differs from the pair sum of the signed relation by the product of one total sum and the difference of total sums. Its grade in the raw character is at least \(R+m-s>-w\). Formula \eqref{calc:136b} then gives precisely \eqref{calc:136l} for the ground character on that norm. This proves compatibility for every lifted endpoint, hence for the full character and the inverse iteration. Applying the same unramified inducing comparison as Proposition~\ref{calc:130} completes the fixed-label assertion.
\end{proof}

\noindent\emph{Restriction below a quadratic break.}
Let \(P/F\) be ramified quadratic of break \(j\). For
\(0\le h<j\), inclusion induces an isomorphism
\[
          W_P/W_P^{h+}\ \simeq\ W_F/W_F^{h+}.
\]
Indeed the Herbrand function is the identity through \(j\),
so \(W_P^{h+}=W_P\cap W_F^{h+}\), and \(W_F^{h+}\) still
maps onto \(\Gal(P/F)\). In particular every character of
\(W_P\) of break at most \(h\) extends uniquely subject to
the same bound. Its order is unchanged. This includes the
unramified characters. At \(h=j\) the surjectivity used here
fails.

It follows that an irreducible quadratic representation \(V\)
of odd Swan conductor \(S\), induced from a quadratic field
of least possible break \(d\), satisfies \(3d\le S\).
Indeed unramified induction would give even Swan. Write
\(V=\Ind_{D/P}\theta\) over its base \(P\), and let \(\tau\)
be the nontrivial automorphism of \(D/P\).
Then \(\Sw_D\theta=S-d\). If \(S<3d\), put
\(h=\max(0,S-2d)<d\). For \(x\in\pp_D^{h+1}\) we have
\[
 \frac{1+\tau x}{1+x}\in U_D^{h+1+d},\qquad h+1+d>S-d .
\]
Thus \(\theta^\tau/\theta\) is nontrivial and has break at
most \(h\). By the isomorphism it descends to \(P\), hence
is fixed by \(\tau\). It is also inverted by \(\tau\), so
the descended character is quadratic. It fixes \(V\) under
twisting. The two eigenspaces of an intertwiner give induction
from its field, contrary to minimality. This rank-two bound
is independent of any inequality on a quartic Swan conductor.

\begin{proposition}[Scalar and unramified comparison above twelve times the ramification index]\label{calcs:D2.16}
For every finite extension \(F/\mathbf Q_2\), there is a local
bijection between rank-four supercuspidals and irreducible
rank-four Weil representations of odd minimum Swan conductor
\(s>12e\), including their scalar-twist orbits. It preserves
determinants, all signed scalar factors and the factors of every
test induced from the unramified quadratic extension. Ramified
and primitive quadratic tests require separate comparisons.
\end{proposition}
\begin{proof}
By Proposition~\ref{calcs:D2.7} we can assume \(12e<s<16e\).
Put \(K=\lfloor s/4\rfloor\ge3e,\ n=(s+1)/2\).
We combine Proposition~\ref{calc:131a} with the enhanced block construction now available for
\begin{equation}\label{calc:137b}
\fitmath{.86\linewidth}{s>6j,\qquad l>j,\qquad m=n-j,\quad S=s-2j .}
\end{equation}
\proofstep{1}{Block classes}\hypertarget{proofstep:4011808}{} 

All the class arguments of \eqref{calc:133a} extend to \eqref{calc:137b}.
We detail the estimates to specify exactly what is being used.
The within-pair increment \(l\) exceeds the two cross increments
\(j\). In the nonnormal case the point stabilizer interchanges
the cross letters. In the normal case the two cross increments
sum to \(2j\), and inequality between them would force their
smaller value to equal \(l\) by the ultrametric inequality,
impossible. Thus \eqref{calc:133b} holds. The enhanced comparison \eqref{calc:133c}
requires only \(n>3j\). For two ordered presentations \(j\le j'\),
the closest-pair proof recovers the common intermediate, since
any other intermediate of the second field would have break
\((l'+j')/2>j'\). The evaluation bound \eqref{calc:133d} is unchanged.
Relative transport followed by the new fixed-coefficient inverse
therefore gives identical arithmetic outputs, as in \eqref{calc:133a}.

In \eqref{calc:133e}, a second field with break at most \(j\) would give
a character \(\eta\) trivial on \(U_P^{j+1}\). Its determinant
twist is trivial on the ordinary group since \(m>2j\).
The two alternatives are excluded by \(l>j\) and \(m>2j\)
respectively. Relative polynomial agreement again implies
quartic agreement by the two cross distances. Thus both
constructions descend to classes and are inverse. The lower
scalar shifts in \eqref{calc:133a} use only
\(2(m-j)\ge m,\ m-j+l\ge m\). Hence equivariance also holds.
All these arguments use the relative label with its correction, without requiring that the correction kill \(P^\times\).

\proofstep{2}{Compatibility with the character construction}\hypertarget{proofstep:4013423}{} 

Suppose first that \(Y\) is produced by Proposition~\ref{calc:131a} from \(D_A/F\),
and also by \eqref{calc:137b} over \(P/F\) of break \(j\).
As in \eqref{calc:134a}, \(P\subset D_A\) by line recovery, and
the relative block is obtained by character induction from \(D_A/P\)
up to conjugation. Write \(l_A\) for its break.
Then \(l_A\le K,\ 2j+l_A\le2K,\ S>2K+l_A\ge3l_A\).
Equation \eqref{calc:134b} shows that the relative compact break is \(l_A\),
so \(l_A>j\). Conversely any such intermediate with \(l_A>j\)
gives the eligible block, since here \(s>12e\ge6j\).
The compact inverses agree by \eqref{calc:134c}, with one refinement to
its inequalities. Namely
\begin{equation}\label{calc:137c}
\fitmath{.86\linewidth}{D_*=\min(S-2l_A,2\lfloor S/4\rfloor+2)
                  \ \ge n-2j,\qquad D_*>2j .}
\end{equation}
The first bound uses \(s>4l_A\). For the second use
\(s>2(2j+l_A)\) and \(S>4j\) separately. Thus the two distant
factors contribute \(2+2j\) to the quartic evaluation, giving
the required weight \(n+4\) even if \(n\le4j\).
Compact separation identifies the inverses.

Conversely suppose a compact class admits both constructions.
The enhanced presentation gives a quadratic self-twist
\(\omega_{P/F}\) by \eqref{calc:137b} and scalar equivariance.
Consequently its arithmetic output under \eqref{eq:calculation-77} has that twist.
It is trivial on \(W_F^{(s-K)/4}\) since \(j\le2e\)
and \(s>12e,\ K\le s/4\). Hence \(P\subset D_A\)
for the field of the arithmetic line. The compact presentations
have the same \(w\) by \eqref{calc:116b} since the character presentation
has \(w\le2K<n\). Thus \(l_A=w-2j=l>j\).
The arithmetic overlap just proved supplies a block with this
compact inverse, and uniqueness for \eqref{calc:137b} gives equality.
This argument avoids a closest-pair assertion at ordinary
precision when \(n\le4j\).

\proofstep{3}{Compact and arithmetic exhaustion}\hypertarget{proofstep:4015334}{} 

On the compact side \eqref{calc:134d} covers \(w\le2K\). In the other
range Proposition~\ref{calcs:D2.14} gives an enhanced presentation with \(l>j\), so
\eqref{calc:137b} applies.

On the arithmetic side \eqref{calc:129a} excludes primitive quartic
representations. An inducing system of four lines gives a totally
ramified quartic by odd Swan and the residue-degree factor in
induction. If it has no quadratic intermediate, Proposition~\ref{calc:131a} applies
since \(w<6e\) and the three increments equal \(w/3\).
Otherwise there is a system of two blocks, as there is also
for any remaining imprimitive representation. Choose an inducing
quadratic \(P/F\) of least break \(j\). It is ramified by
the same residue-degree argument. Its irreducible block \(V\)
has Swan \(S=s-2j>4j\) by induction and \(s>12e\).
We use the purely local rank-two correspondence and any odd
compact presentation for \(V\), with field \(D/P\) of break \(l\).

If \(l>j\), use \eqref{calc:137b}. If \(l\le j\), the relative quadratic
character of \(D/P\) is a self-twist of that compact class.
Indeed its determinant twist kills the field by the norm and
kills the ordinary matrix group since \(m>2j\).
Hence \(V\) is induced from a character of \(D\), by the
two eigenspaces of the self-intertwiner. It follows that
\(Y\) is a character induction from \(D/F\).
In fact \(l=j\). If \(l<j\), every quadratic character of \(P\)
of break at most \(l\) descends from \(F\) by the restriction
argument preceding this proposition. This would give another
quadratic inducing field of break \(l<j\).
When \(l=j\) the two cross increments sum to \(2j\). If
they were unequal their minimum would be the increment
between the two roots in the opposite pair, namely \(l=j\),
by the ultrametric inequality. This contradicts their sum.
Hence the three increments are all \(j\). Thus \(w=3j\le6e\le2K\)
and \(\max b_{ij}=j\le K\), so \eqref{eq:calculation-77} applies.
This proves arithmetic exhaustion without any assumption on
which relative defining fields induce the primitive blocks.

The two constructions thus agree on both intersections,
which proves the proposition. The general outer-depth comparisons
for an odd quartic with matching determinant and scalar factors
also apply. The full quadratic comparison of
Proposition~\ref{calcs:D2.7} retains its stated bound.
\end{proof}

\begin{proposition}[Same-field tests after the quadratic refinement]\label{calcs:D2.17}
For an enhanced block with odd \(s>6j\) and \(l>j\), the same-field ramified tests retain the two ranges of Proposition~\ref{calcs:D2.11}: \(b\ge4j+1\), or \(3j\le b<4j\) with \(\max(s/4,\Sw\chi)>2j\). The signed comparison includes every scalar translate in these ranges.
\end{proposition}
\begin{proof}
Proposition~\ref{calcs:D2.11} treats \(l\ge2j\), so it remains
to consider \(j<l<2j\).
We retain the notation of \eqref{calc:132a} and \eqref{calc:136a}, in particular \(n=(s+1)/2\),
\(m=n-j,\ R=m-j\). The extra correction on the source satisfies
\begin{equation}\label{calc:138a}
\fitmath{.86\linewidth}{\rho(F_d)=\psi_P(D_0 p d/(A+d^2)),\qquad
                     \rho=\Lambda'/\Lambda .}
\end{equation}
Indeed \(F_d=(\beta+d)(\beta+\bar d)\) differs from
\(\beta^2+N_{P/F}d\) relatively by grade at least \(2j+g\).
The logarithmic derivative at the latter expression is
\(2\beta^2/(\beta^2+N_{P/F}d)\). Its grade is at least \(2j\),
and its difference from the valuation index is zero modulo
grade \(2j+1\), since the index can be taken to be two or zero
according to the leading term. Both explicit phases of \eqref{calc:136d}
are therefore one.

Write \(F_d\) as a product of scalar endpoints up to a ground
factor and \(U_D^{2j}\). Repeat \eqref{calc:136f}--\eqref{calc:136k}, now comparing the
product with \(X^2+N_{P/F}d\) instead of a constant. The same
weighted division applies since that polynomial has no cancellation
at the weight of \(\beta\). At \(y^2=A\) the three coefficients
in \eqref{calc:136g} are now, modulo grade \(2j\),
\begin{equation*}
\fitmath{.987\linewidth}{0,\quad A/(A+N_{P/F}d),\quad 0 .}
\end{equation*}
Thus \eqref{calc:136j} still holds. For \(r=s-4j\), the second coefficient
of \eqref{calc:136i} now satisfies
\begin{equation*}
\fitmath{.987\linewidth}{e_2(b)\equiv\frac{D_0^2 N_{P/F}d}{(A+N_{P/F}d)^2}
        \equiv \left(\frac{D_0 d}{A+d^2}\right)^2
                       \pmod{\partial\ge2r+2j}.}
\end{equation*}
This follows from \(e_2+e_2^2\) in the binary identity of \eqref{calc:136a},
using \(N_{P/F}d/d^2\in U_P^j\). For the \(V,U\) of \eqref{calc:136k},
subtract the indicated square from \(V^2+A U^2\).
The cross error in completing this square gains \(2j\)
since both \(V\) and \(D_0d/(A+d^2)\) have grade at least \(r\).
The same parity argument gives
\(v_P(V-D_0d/(A+d^2))\ge(s-3j)/2 .\)
The \(2A U\) term is killed exactly as in \eqref{calc:136k}. Thus the
product of the inverse \(L\)-values of \eqref{calc:136d} gives \eqref{calc:138a}.
The sign in the exponent is immaterial since its \(P\)-grade
is at least \(-2j+(l+g)/2\) and \(v_P2\ge j\).

\proofstep{1}{Pairing the two displaced endpoints}\hypertarget{proofstep:4020504}{} 

If the scalar is present then \(h>b/2\ge3j/2\). Pair the two
source arguments \emph{before} applying the ordinary condition.
Indeed in the notation of \eqref{calc:132c}, with \(R=n-2j\), we have
\begin{equation*}
\fitmath{.987\linewidth}{v_D(z_i)\ge R,\quad v_D(z_1+z_2)\ge R+2j=n,\quad
 v_D(z_1z_2)\ge2R\ge m .}
\end{equation*}
The sum bound follows by comparing the two fractions to relative
grade \(2j\), using conjugation and \(v_D2\ge2j\).
Thus \((1+z_1)(1+z_2)\) lies in the ordinary group of the
enhanced source. For \(y_i\) of \eqref{calc:132c} one still has
\(v_D y_i\ge2h-2j+g>h-j/2\), so its norm reaches the ordinary
group of the translated test. Its trace also does since
\((2h-2j+g+l)/2>h-j/2\). The linear terms cancel above.
Below the excess \(\sum_i\Delta_i z_i\) has grade at least
\(g-4j+2j>-w\), again by comparing the fractions to relative
grade \(2j\). Each norm term
\((d_i+\Delta_i)N_{D/P}y_i\) has grade at least \(g-2j\) over
\(P\). They agree to relative grade \(j\), hence their sum
is killed by the raw character.

There remains precisely the cross term
\begin{equation}\label{calc:138b}
\fitmath{.86\linewidth}{\psi_D(-\beta z_1 z_2)
   =\psi_D(-\beta N_{P/F}\Delta/F_d)
   =\psi_P(D_0p q/(A+d^2)).}
\end{equation}
Indeed the middle exponent has grade at least \(g-4j\).
Replacing \(N\Delta\) by \(-D_0 q\) gains \(2j\) in \(D\)
by \(N\Delta=N d_{\rm add}\,N r_q\) in \eqref{calc:130b}. Replacing \(F_d\) by \(A+d^2\) gains at least
\(\min(l,2j)\), using
\(F_d=-A+N_{P/F}d+(p+\Tr_{P/F}d)\beta\)
and the distinct dominant grades. Both errors have grade
greater than \(-2j-l\). The remaining relative trace gives
\eqref{calc:138b}. With no scalar put \(q=0\) and this factor is one.
After the source label ratio in \eqref{calc:138a} the extra factor on
the right of \eqref{calc:132b} is therefore
\begin{equation}\label{calc:138c}
\fitmath{.86\linewidth}{\psi_P(-D_0p c/(A+d^2)).}
\end{equation}
To compare the test, put \(u(X)=(A+pX+X^2)/X^{2I}\).
One has
\begin{equation}\label{calc:138d}
\fitmath{.86\linewidth}{\frac{Z_d}{N_{P/F}(u(d))}
   \equiv 1+J\pmod{U_P^{2j+1}},\qquad
 J=\frac{p(d-\bar d)}{A+d^2},\qquad
 v_P J\ge j+(l+g)/2 .}
\end{equation}
Indeed the quotient equals \(\bar u(d)/\bar u(\bar d)\),
where conjugation on the polynomial acts on coefficients only.
The difference of the square or inverse-square terms has
relative grade at least \(2j+g\). In the linear term, replacing
the conjugate coefficients by the original ones and replacing
\(\bar d\) by \(d\) in denominators gains \(j\). Dropping the
linear denominator term gains \((l+g)/2\). All these errors
have grade strictly above \(2j\). The upper case produces
a minus sign which is immaterial since \(v_P2\ge j\).

In the valuation basis \(1,c^{-1}\) the ground projection of
\(J\) is \(\Tr_{P/F}(cJ/(c-\bar c))\).
It has ground grade above \(j/2\) since the projection preserves
valuation. Consequently \eqref{calc:130c} gives
\begin{equation}\label{calc:138e}
\fitmath{.86\linewidth}{\kappa\!\left(1+\Tr_{P/F}
                  \frac{cJ}{c-\bar c}\right)
       =\psi_P(D_0p c/(A+d^2)),}
\end{equation}
as \(d-\bar d=c-\bar c\). A remainder of grade \(2j+1\)
in \eqref{calc:138d} has trivial effect on this ground character. The
other coordinate has \(v_P(x/c)>j\) after extracting the
ground factor. For \(b\ge4j+1\) use Step~1 of the proof of
\eqref{calc:18}. The quotient of the two labels is one on
\(1+x/c\) at this precision, and restricts to \(\kappa\)
on the ground field. Thus it kills the norm in \eqref{calc:138d}
and supplies \eqref{calc:138e} on the remaining factor, cancelling
\eqref{calc:138c}. The deeper kernel \(U_P^{2j+1}\) alone would
not suffice for the coordinate \(1+x/c\).

In the small-core range, the change from \(Z_d\) to \(Z(c)\)
in \eqref{calc:132f} only introduces a norm times an element of
\(U_P^{2j+1}\). In particular the same computation gives
\(\kappa(\ell_A)\) in \eqref{calc:105c}, and \(v_P(x_A/c)>j\).
For this last bound \eqref{calc:105g} is already one. In fact
\(h_x=\max(0,-v_Fx_A)<(b-j)/2\). We use the true midpoint
\(J'=\lfloor(b-j)/2\rfloor+1\) and
\(I'=\lceil(b-j)/2\rceil\) in the Tate comparison.
The trace of an increment of grade \(I'\) is in the ordinary
scalar group, and its norm has grade \(\ge I'>h_x\).
Both characters are therefore ordinary with the prescribed
coefficients on \(J'\), and both residual phases on \(I'\)
coincide. Hence \(R_{x_A}=1\).
All omitted scalar references and the two-field replacement
are now exactly as in \eqref{calc:132e}--\eqref{calc:132f} and \eqref{calc:105j}--\eqref{calc:105l}.
\end{proof}

\begin{proposition}[The lower quadratic comparison from the first increment]\label{calcs:D2.18}
For a matched source above \(12e\), let \(a\) be its first
increment, namely the first break of an enhanced block or one
third of the wild different \(w\) in the equal-increment case. For an odd
quadratic core of Swan conductor \(b\) translated by a scalar of
height \(h\), put \(k=\max(s/4,h)\). The signed comparison holds if
\begin{equation}\label{calc:139a}
\fitmath{.86\linewidth}{{3b<4k+a .}}
\end{equation}
In particular \(3b\le s\) suffices for every scalar translate.
\end{proposition}
\begin{proof}
Take any matched source of Proposition~\ref{calcs:D2.16}. There is a presentation of
one of the following two forms.

\noindent\(\bullet\)\enspace An enhanced block as in \eqref{calc:137b}. Put \(a=j\).

\noindent\(\bullet\)\enspace An arithmetic line with all three conjugate increments equal
  to \(a=w/3\). We use its compact inverse at the arithmetic coefficient
  as in Proposition~\ref{calc:131}.

Indeed, for a character induction with unequal increments take
the closest-pair field in Proposition~\ref{calcs:D2.10}. Its relative break exceeds its
first break. The overlap proof of Proposition~\ref{calcs:D2.16} gives the first description.
For the second description \(a<2e\) in the primitive defining-field
case. In a tower of equal increments the relative break is also
\(a\), so \(a=2e\) is impossible by the quadratic break rule
over the intermediate field. In both descriptions \(s>6a\).
For \(s>16e\) one may use the same argument with \(K=4e\),
by \eqref{calc:124a}, Proposition~\ref{calcs:D2.10} and the overlap proof of Proposition~\ref{calcs:D2.16}. Alternatively
the comparison itself there already follows from Proposition~\ref{calcs:D2.7}.

Write \(b=2t\) for the Swan conductor of the locally matched
core. We compute the phase under \eqref{calc:139a}, including the
range beyond \(3b=4k\). The block argument also applies separately
to \eqref{calc:137b} whenever \(s>6j\).

Move any lower scalar to the source and choose the indicated
presentation afresh. The first break of an enhanced block
is unchanged under the lower shift by \eqref{calc:133a}. For equal increments keep the same arithmetic field. Use
the lower-twist argument of Proposition~\ref{calcs:D2.10}, including
the displacement from \eqref{calc:131f} when \(w>K\), with
\(K=\min(4e,\lfloor s/4\rfloor)\). Thus \(z=\beta+q\) with \(q=0\) or \(v_Fq=-h=-k\)
in the upper case. Write \(B\) for the genuine quadratic compact
coefficient of the core, \(p_T=\tr B,\ N=\det B\),
\(\Omega=\det T\) for its central character, and
\(\Gamma=\Lambda(\chi\circ N_{D/F})\), resetting \(\chi=1\)
after absorption of a lower twist. Relative to the two
standard factors of the translated source and its further twist
by \(\Omega\), we prove the common formula
\begin{equation}\label{calc:139b}
\fitmath{.86\linewidth}{\psi_F(N\Tr_{D/F} z^{-1}).}
\end{equation}
\proofstep{1}{Ordinary precision for equal increments}\hypertarget{proofstep:4027939}{} 

Write \(\partial=4v_F\), and \(E=e_{2,D/F}\).
In both cases the following bounds hold for every \(x\):
\begin{equation}\label{calc:139c}
\fitmath{.86\linewidth}{\partial E(x)\ge2\partial x+2a,\qquad
 \partial e_i(x)\ge i\partial x+w\quad(i=1,3),\qquad w\ge3a .}
\end{equation}
We use \eqref{calc:135f} in a tower. For equal increments the normalized
uniformizer polynomial has \(\partial p_2\ge2+2a\) by the
distance calculation of \eqref{calc:131b}, since \(\partial(6)=4e\ge2a\).
The first valuation-basis proof of \eqref{calc:131c} only requires
\(w\ge2a\) and the polar gain \(w\), and gives the first bound.
For \(e_3\) use the norm times the trace of the reciprocal.

When \(w=3a\), the correction \(\theta/\Lambda\) of Proposition~\ref{calc:131}
at the true arithmetic coefficient kills
\begin{equation}\label{calc:139d}
\fitmath{.86\linewidth}{U_D^v\qquad (v>\max(2a+1,2)).}
\end{equation}
For \(w=1\) use \eqref{calc:107r}, available since \(s>12e\).
Otherwise apply Proposition~\ref{calcs:D2.10} with \(K_0=\lceil w/2\rceil<w\).
Here \(s>4K_0\) since \(K_0\le3e\).
We use only the already established correction, evaluated
at a sharper precision. In the two formal sums of \eqref{calc:118c}
localize at the dual grades
\begin{equation*}
\fitmath{.987\linewidth}{I_M=\lfloor M/2-a\rfloor+1,\qquad
 L_M=M+1-w-I_M=\lceil M/2-2a\rceil ,
 \qquad M=\max(s,4h').}
\end{equation*}
Here \(h'\) is the scalar height in those sums. Indeed \(I_M\)
is at least the true midpoint \(J_M\) and no larger than the
former \(I_M\) of \eqref{calc:131e} since \(3a-K_0\le2a\).
The scalar phase at \(I_M\) is trivial by \(2I_M+2a>M\).
On \(L_M\) it has the same trace-square expression since
\(L_M+w>M/2\). Translation at \(I_M\) therefore restricts the
formal Gaussians to \(L_M\), using the very same refinements.
In the upper Fourier calculation the translating vector has
grade at least \(L_s+4h'-s\ge L_{4h'}\). Thus the two unit
expressions of \eqref{calc:118c} use \(L_s,I_s\) here.
At an odd increment, or a change of increment, of grade \(v\)
the exponent in either has grade at least
\(-s+v+2L_s+2a\ge v-2a .\)
The cubic character is already trivial in grade
\(3a-K_0\le2a\) by Proposition~\ref{calcs:D2.10}. In the norm character of \eqref{calc:122h}
one can take \(\partial d_1\ge-2a\), since \eqref{calc:131f} at \(t=1\)
is trivial at \(I_0=\lfloor-a\rfloor+1\) by \eqref{calc:139c} and
\(1-w-I_0=-3a+\lceil a\rceil\ge-2a\).
The norm exponent at an odd increment or a change of grade
\(v\) consequently has traced grade at least \(s-8a+v>v-2a\),
by the linear arguments after \eqref{calc:118c}. The ground discriminant
character kills principal units. Indeed in the primitive case
wild inertia acts by the four-group of double transpositions.
In a tower with equal breaks the relative quadratic character
\(\xi\) of \(P^\times\) has \(\xi^\sigma/\xi\) unramified,
since \(\sigma y/y\in U_P^{a+1}\) for \(y\in U_P^1\).
The normal closure is therefore unramified over \(D\), and
inertia acts regularly of order four with all three nonidentity
elements of the same positive lower break. That group is elementary
abelian by the additive ramification quotient, so it too acts by
even permutations. The tame inertia quotient has odd order.
Finally use \eqref{calc:107q} with grades \(1,v-1\) at the even grades
\(v\equiv2\bmod4,\ v>2a+1\). The difference at grade \(v-1\)
is killed by the strict bounds just proved. This gives \eqref{calc:139d}
by generation and continuity.

\proofstep{2}{Evaluation of the compact quotient}\hypertarget{proofstep:4031471}{} 

Put \(u=k-t\). By \eqref{calc:139a},
\begin{equation*}
\fitmath{.987\linewidth}{k>3a/2,\quad u> k/3-a/6>0,\quad
 2u+a/2>t,\quad 4u>t,\quad u+w/4>t/2 .}
\end{equation*}
The exact compact quotient is \eqref{calc:21}, in either order of the
translating scalar, by the lower resultant or the division of
the upper resultant by the two scalar endpoints. For \(h>t\)
the central character \(\Omega\) is ordinary at \(p_T\) on
ground grade \(\lceil h/2\rceil\), since its image in the
quadratic compact field has grade at least \((b+1)/2\).
Thus the upper endpoints at \(q,q+p_T\) are valid for a
primitive core as well. The first
unit has grade at least \(8u\). For a block this reaches the
enhanced grade since \(8u>2k-a\ge s/2-j\) and the grade
is integral. For equal increments it
reaches the true arithmetic midpoint by the same inequality
and exceeds \(2a+1\). For the latter use
\(8u>(8k-4a)/3\), \(a<2k/3,\ k>3\), which give
\(8u-2a>4k/9>1\). Thus \eqref{calc:139d} applies.
The scalar in \(\Gamma\) is ordinary at that unit too. Indeed
the trace has order at least \(2u+w/4>k/2\), the second
term has order at least \(4u+a/2>k\), and the third and
fourth have orders at least \(6u+w/4,8u>k\).
Consequently this first factor gives the negative exponent
\(-N\Tr z^{-1}\), since the denominator replacement
error has traced order at least \(2k-3t+w/4>0\).

In each other norm in \eqref{calc:21} the first increment has order
at least \(u+w/4>t/2\). The remaining terms have orders
at least \(2u+a/2,\ 3u+w/4,\ 4u\), all strictly above \(t\).
Thus the two genuine ordinary laws contribute
\((p_T^2-\tr(B^2))\Tr z^{-1} =2N\Tr z^{-1}\), giving \eqref{calc:139b}.

\proofstep{3}{Arithmetic evaluation over a block}\hypertarget{proofstep:4033197}{} 

For \(Y=\Ind_{P/F} V'\) take the virtual
\(W(T)=T-1-\det T\). Induction in rank zero turns the arithmetic
quotient into
\begin{equation*}
\fitmath{.987\linewidth}{w_P\big(W(T_P)\otimes V'\chi_P\big).}
\end{equation*}
The high quadratic here has depth \(H=2k-j>2j\). If \(t<j\),
the restricted core has depth at most \(t\), giving one by
determinant-relative stability. The same follows in \eqref{calc:139b}
from \(k-2t+w/4>0\).

Suppose \(t>j\) (equality is impossible). Then the restricted
core has depth at most \(2t-j\), and
\(2H-3(2t-j)=4k-3b+j>0 .\)
We use the high quadratic formula proved in
Lemma~\ref{calcs:D1.4}, with the low input $T_P$ of rank two.
The proof there uses the sum and induction rules in
ranks one and two, including the case of a split restriction.
The high compact coefficient over \(P\), with additive character
\(\psi_P(\pi_P^{-j}\cdot)\) of conductor exponent one, is
\begin{equation*}
\fitmath{.987\linewidth}{C=\pi_P^j(z+\Delta),\qquad
             \Delta=0\ \text{or}\ v_P\Delta\ge-k-j .}
\end{equation*}
Indeed the upper scalar has true ordinary coefficient \(q+\Delta\)
in raw units by \eqref{calc:130b}. On matrix increments of order \(>H/2\)
the original type is ordinary and the quadratic determinant term
is killed by the scalar, proving the assertion for the translated
type. The raw phase is thus
\begin{equation*}
\fitmath{.987\linewidth}{\psi_P\!\left(\pi_P^{-2j} A_{T_P}
                      \Tr_{D/P}((z+\Delta)^{-1})\right).}
\end{equation*}
The quadratic restriction estimate and compact scalar estimate
quoted in \eqref{calc:110g} give the two errors
\begin{equation*}
\fitmath{.987\linewidth}{v_P(\pi_P^{-2j} A_{T_P}-A_T)\ge-3t-j,\qquad
                 v_P(A_T-N)\ge-3t .}
\end{equation*}
To see the precision in the first estimate, take a common
odd tame Sylow field $B_0/F$ as in the proof of
Lemma~\ref{calcs:D1.4}, of ramification index $r$.
Then $PB_0/B_0$ has break $rj$ and the same raw normalizer
$\pi_P^{-j}$. Over $PB_0$ the quadratic restriction estimate
gives intrinsic grade $\ge-r(3t+j)$. By the trace-mean argument
there, replacing the two coefficients by the embedded ground
ones costs errors of grades at least
\[
 -3r(2t-j)/2-2rj\quad\text{and}\quad -3rt,
\]
respectively. The first includes multiplication by
$\pi_P^{-2j}$, and the second includes the ramification index
two over $B_0$. Both are at least $-r(3t+j)$.
The high reciprocal substitution in that proof has error of
order at least $4H/3>2(2t-j)$ in normalized $P$-units.
Thus these estimates use no compact base change.

The reciprocal trace has \(P\)-grade at least \(2k+l/2\).
Both errors are therefore invisible since \(2k-3t+l/2>0\)
by \(l>j\) and \eqref{calc:139a}. Replacing \(z+\Delta\) by \(z\) after
this substitution costs an exponent of grade at least
\(3k-j-4t+l/2>-j\). Indeed
\(3k-4t+l/2>(k-2j)/3+l/2>0\).
Transitivity now gives \eqref{calc:139b}.

\proofstep{4}{Arithmetic evaluation for equal increments}\hypertarget{proofstep:4035831}{} Now assume the conjugate increments are equal. 

Here \(s>12e,\ w=3a,\ k>3a/2\). We use the inducing field \(D\),
and if necessary the odd tame Sylow field of \eqref{calc:19}, with all
orders divided by its tame index. There is a quadratic flag with
both breaks \(a\) in these units. The twisted line on \(D\)
has Swan \(4k-3a\) and raw coefficient \(z\) on grade
\(I=\lfloor2k-a\rfloor+1 .\)
For a scalar this uses \eqref{calc:139c} since \(2I+2a>4k,\ 4I>4k\),
and the trace and third term have the required gains.
For the original line it follows from the true midpoint.
The tame pullback is ordinary at the same scaled grade because
\(2I>4k-3a\). The Swan assertion uses \(k>a\) for an upper
scalar and the subgroup formula beyond the last permutation
break. In the equal tower this last break is \(a\) by the
unramified normal-closure argument above.

If \(t\le a\), the restricted depth is at most \(a\), and
\(4k-3a>2a\) gives stability. In \eqref{calc:139b} the exponent has
valuation at least \(k-2t+3a/4>0\). Otherwise the restricted
depth is at most \(4t-3a\), with
\(2(4k-3a)-3(4t-3a)=8k-12t+3a>0 .\)
We apply the rank-two high scalar calculation of \eqref{calc:19} and \eqref{calc:110g}.
In the flag, the first restriction error has grade at least
\(-3t-a\) in quadratic units and hence \(-6t-2a\) in
quartic units. For the second, the bound is
\(-3(2t-a)-a-4a=-6t-2a\), including the square of the
first raw normalizer. These orders use the original units
also after tame extension. They are killed by the genuine inverse coefficient
of grade \(4k\), since \(4k-6t+a>0\). The tame scalar estimate
replacing \(A_T\) by \(N\) gives grade at least \(-6t\) and
is killed as well. If the true raw midpoint coefficient is \(z'\),
then comparison at \(I\) gives
\begin{equation*}
\fitmath{.987\linewidth}{\partial\big(N((z')^{-1}-z^{-1})\big)
                    \ge 1-w+8(k-t)-I> -w}
\end{equation*}
over \(F\), since \(8(k-t)>2k-a\) and \(8(k-t)\) is integral.
After tame extension of index \(r\) the bound in intrinsic grades
is \(1-rw+r(8(k-t)-I)\). Thus the midpoint substitution is
valid there too. The trace and odd-degree descent of \eqref{calc:19} give
\eqref{calc:139b} over \(F\): the high slope exceeds \(t\), the two
virtual factors have dimension zero, and the resulting relative
roots have two-power order. This proves \eqref{calc:139a}, with the signed
standard references restored by Proposition~\ref{calcs:D2.16}. Distinct slopes give
the conductor and Euler assertions.
\end{proof}

\section{The two families and their midpoint laws}\label{sec:end-D2}\runningguide{Part \thepart\quad\S\thesection\qquad The two families and their midpoint laws}

We compare the partition given by the first quadratic break with the
partition given by the compact coefficient. We then derive the
midpoint identity separately for strict pairs and for equal
increments.

\subsection{The two partitions at the first break}

\begin{proposition}[Arithmetic alternatives at the first quadratic break]\label{calcs:D2.19}
Let \(Y=\Ind_{P/F}V\) be irreducible of odd Swan conductor \(s>5j\), where \(P/F\) has break \(j\), and let \(l\) be the relative compact quadratic break. If \(l>j\), this inequality is intrinsic and \(P\) is the unique quadratic inducing field of break at most \(j\). If \(P\) has least inducing break and \(l\le j\), then \(l=j\) and \(Y\) is induced from a quartic character with all three conjugate increments equal to \(j\).
\end{proposition}
\begin{proof}
The next classification aligns the two sides at the level of
fields and coefficient precision. It does not extend Proposition~\ref{calcs:D2.16}
below its stated bound.

\proofstep{1}{Arithmetic alternatives at the first break}\hypertarget{proofstep:4038912}{} 

Let \(s\) be odd and let \(Y=\Ind_{P/F}V\) be irreducible of
Swan \(s\), where \(P/F\) is ramified quadratic of break \(j\). Put
\begin{equation}\label{calc:140a}
\fitmath{.86\linewidth}{S=s-2j,\qquad m=(S+1)/2,\qquad s>5j .}
\end{equation}
Thus \(V\) has dimension two and odd Swan \(S>3j\). Write \(l\) for
the break of the quadratic field of any ordinary compact presentation
of its rank-two correspondent over \(P\). We claim the following.

\noindent\(\bullet\)\enspace The condition \(l>j\) is intrinsic. In that case \(P\) is the unique
  quadratic inducing field of \(Y\) of break at most \(j\), and \(V\)
  is intrinsic up to conjugacy.

\noindent\(\bullet\)\enspace If \(P\) has least break among the quadratic inducing fields of \(Y\)
  and \(l\le j\), then \(l=j\). The representation \(Y\) is induced
  from a character of a totally ramified arithmetic quartic with
  quadratic intermediate \(P\) and all three conjugate increments \(j\).

The first condition does not imply that an arithmetic line exists
over the compact defining field. The assertions concern arithmetic
exhaustion and field recovery, independently of the correction
needed in the scalar comparison.

\proofstep{2}{The small relative break}\hypertarget{proofstep:4040159}{} 

Suppose first that \(V\) is primitive. Then \(S<12e\) by \eqref{calc:129a}
over \(P\), and \(h=\Sw_P\det V\le S/3\). To see the latter
bound, restrict to the maximal tame subfield \(T/P\) of the
projective extension as in \eqref{calc:129a}, with \(t=e(T/P),\ r=tS/3\).
The projective wild group is a four-group of sole break \(r\)
over \(T\). On a quadratic subfield \(M/T\) the two characters
\(\xi,\xi^\tau\) of the restriction have Swan \(2r\) and ratio
of break \(r\). Since \(r<2e_T=e_M\), squaring \(U_M^{r+1}\)
lands in \(U_M^{2r+1}\). Thus \(\xi^2(\xi^\tau/\xi)\) has Swan
at most \(r\). By the subgroup theorem a determinant break above
\(r\) on \(T\) is impossible, proving \(th\le r\).

We use a coefficient \(c\) of grade \(-S\) over \(P\) for the
normalized character of conductor exponent one. The trace and
\(2c\) have different parities of grade in the quadratic field,
so
\(l=\min(4e,S+2v_P\Tr_{D/P}c).\)
Indeed \(c\) scales over \(P\) to a uniformizer. On \(U_P^a\),
\(a=\lceil(S+1)/4\rceil\), the determinant is ordinary at this
trace by the central character of the compact type. Its valuation
is \(-h\) if \(h\ge a\), and is at least \(1-a\) otherwise.
Hence
\begin{equation}\label{calc:140b}
\fitmath{.86\linewidth}{l\ge\min(4e,S-2h,S+2-2a)\ge S/3>j .}
\end{equation}
If \(V\) is imprimitive, choose a quadratic inducing field \(D_A/P\)
of least break \(d\). Odd Swan excludes unramified induction.
By the restriction argument preceding
Proposition~\ref{calcs:D2.16}, \(3d\le S\). Write
\(V=\Ind_{D_A/P}\theta\), so \(\Sw_{D_A}\theta=S-d\).

The relative break needed here follows just from the determinant, without \eqref{calc:134b}. Write \(h=\Sw_P(\theta|_{P^\times}\omega_{D_A/P})\). For \(S=3d\) one has \(h\le d\), so \eqref{calc:140b} gives \(l\ge d>j\). For \(S>3d\) and \(d\) odd, \(H=(S-d)/2>d\) is integral. The inclusion of \(U_P^H\) into \(U_{D_A}^{2H}\) is onto on the leading residue grade, so \(h=H\). Since \(H\ge\lceil(S+1)/4\rceil\), the ordinary trace formula of \eqref{calc:140b} gives \(l=d\). For \(d\) even one has \(d=2e_P=4e\) and \(h\le\lfloor(S-d)/2\rfloor\). Thus the trace term in the minimum for \(l\) is strictly above \(d\), giving \(l=d\) again. The same argument proves the relative-break assertion at every inducing field satisfying \(S>3d\), whether or not minimality is known in advance.

Consequently \(l\le j\) forces \(d=l\). If \(d<j\), the
quadratic character of \(D_A/P\) descends from a quadratic
character of \(F\) of break \(d\) by the same isomorphism
of ramification quotients below \(j\).
Then \(D_A/F\) has a quadratic intermediate of break \(d<j\),
contradicting minimality of \(P\). For \(d=j\) the different
has wild part \(3j\). If the three increments are unequal,
a unique closer pair invariant under the point stabilizer gives a
quadratic intermediate with larger relative break \(d'>j\).
Indeed for four conjugates the ultrametric partitions are
transitive and thus have equally sized blocks. The new first break
is \((3j-d')/2<j\), again impossible. This proves the second claim.

\proofstep{3}{The larger relative break}\hypertarget{proofstep:4043751}{} 

Suppose \(l>j\). This inequality is preserved by ordinary
companion changes, since \(m>j\) and normalized quadratic
polynomials of isomorphic types agree in weight \(m+2\)
by \eqref{calc:133a}. Set
\(\alpha=\lfloor j/2\rfloor,\qquad M=m-\alpha .\)
Then \(M>j,\ m+\alpha>2j,\ 2M\ge m,\ 2M>S-l\).
The first two strict inequalities follow from \(2m=S+1>3j+1\).
We may require the field label to be ordinary at \(c\) already
on \(U_D^M\), changing its field if needed. Two such presentations
of the same class have normalized quadratic polynomials agreeing
to the following weight
\begin{equation}\label{calc:140c}
\fitmath{.86\linewidth}{m+\alpha+2>2j+2 .}
\end{equation}
Here is the precise use of the degree-two version of \eqref{calc:116a}.
We use \(a=\varpi_F^k\beta^\epsilon=\lambda c^\epsilon\),
where \(4k-\epsilon s=1,\ \epsilon=\pm1,\ c=\pi_P^j\beta\),
and \(\lambda=\varpi_F^k\pi_P^{-\epsilon j}\). In the basis
\(1,a\), change the last column of multiplication by \(a\)
by \(v\in\pp_D^{m+2}\). The compact group and ordinary
matrix character agree by \eqref{calc:133a}. The old discrepancy on grade
\(M\) is additive by \(2M\ge m,\ 2M>S-l\). The two trace errors
of \eqref{calc:116d} have grades at least \(1+M,\ 1-m+2M>0\), and the
inverse expansion in \eqref{calc:116e} has error of grade \(2m-S=1\).
The discrepancy thus changes by the pairing against
\(bv/q_a'(a)\), with \(v_D b=-S-1\) for the derivative of
\(c\) as a function of \(a\), and \(v_D q_a'(a)=1+l\).
Since the normalized trace character on \(D\) has conductor
ideal \(\pp_D^{1-l}\), the annihilator in \(v\)
at grade \(i\) is \(\pp_D^{S+3-i}\). At \(i=m,M\)
these are exactly grades \(m+2,m+\alpha+2\).
This gives adaptation and the claimed precision by the same
power-basis transport and fixed-coefficient separation as \eqref{calc:133a}.
The adapted break is still larger than \(j\).

Suppose another field \(P'/F\) of break at most \(j\) induces
\(Y\). The nontrivial character
\(\eta=\omega_{P'/F}\circ N_{P/F}\) is quadratic and kills
\(U_P^{j+1}\). As in \eqref{calc:133e}, either \(V\eta\simeq V\) or
\(V\eta\simeq V^\sigma\), for the nontrivial \(\sigma\) of \(P/F\).
The first implies induction of \(V\) from the quadratic of \(\eta\)
by the two eigenspaces of an intertwiner. An unramified quadratic
is impossible, and the least inducing break would be \(\le j<S/3\),
contradicting \(l>j\) by the preceding determinant calculation.

\proofstep{4}{Scalar multiplicativity and uniqueness}\hypertarget{proofstep:4046230}{}  In the second case no adaptation in \eqref{calc:140c} is needed. For characters of \(P^\times\) trivial on \(U_P^{j+1}\) put
\(R(\chi)=w_P(V\chi)/w_P(V).\)
When \(S>3j,\ l>j\) we have
\begin{equation}\label{calc:140d}
\fitmath{.86\linewidth}{R(\chi\eta)=R(\chi)R(\eta) .}
\end{equation}
This holds for any two such characters. The assertion is unchanged on rescaling the additive character because that multiplies \(R\) by a character of \(\chi\). We use conductor ideal \(\pp_P\), and write \(c,D,\Lambda\) for any actual odd coefficient, field and label of the relative quadratic type. For \(\chi,\eta\) choose respective scalar coefficients \(z,w\) of \(P\)-order at least \(-j\) on \(U_P^{\lceil m/2\rceil}\), possible since \(m=(S+1)/2>j\). All three twists retain the group and have coefficients \(c+z,c+w,c+z+w\) by the determinant expansion on grade \(m\). In particular
\begin{equation*}
\fitmath{.987\linewidth}{R(\chi)=\psi_P(2z)\,\Lambda(1+z/c)^{-1}
                    \chi\big(N_{D/P}(c+z)\big)^{-1}.}
\end{equation*}
Put \(B=S-2j>j\). In the quotient in \eqref{calc:140d} the additive phases cancel. The cross determinant factors are trivial because \(N_{D/P}(1+\pp_D^B)\subset U_P^{j+1}\): the norm of the increment has grade at least \(B\), and its trace has grade at least \(\lfloor(B+l+1)/2\rfloor\). The field-label correction is evaluated, up to inversion, at
\begin{equation*}
\fitmath{.987\linewidth}{\frac{(c+z+w)c}{(c+z)(c+w)}
                =1-\frac{zw}{(c+z)(c+w)}\in U_D^{2B}.}
\end{equation*}
Here \(2B\ge m\) and \(2B-S=S-4j\ge1-l\), so the ordinary trace law is trivial there. This proves \eqref{calc:140d}.

We now use the invariant additive character \(\psi_F\circ\Tr_{P/F}\). Choose \(\chi\) of height \(j\) taking \(\sigma\pi_P/\pi_P\) to \(-1\). This element is nonzero on the \(j\)-th grade and every character there extends. On units \(\sigma\) changes each argument only by \(U_P^{j+1}\), so \(\chi^\sigma/\chi\) is unramified quadratic. If \(V^\sigma=V\eta\), conjugation and \eqref{calc:140d} imply
\(R(\chi^\sigma)=R(\eta\chi)/R(\eta)=R(\chi).\)
But \(V\chi\) has the same odd Swan \(S\) as \(V\) since \(j<S/2\). Its unramified quadratic multiplier is \(-1\), independently of additive normalization in rank two. This is a contradiction. The least inducing field is therefore unique in this case, and restriction recovers \(V\) up to conjugacy. The compact comparison uses the precision in \eqref{calc:140c}.

We specify how to change the first inducing field. Suppose
\(P\) has least break \(j\) and a distinct inducing quadratic
\(P'\) has break \(k\ge j\) with \(5k<s\). Write \(V'\) for
its block and \(S'=s-2k\). By the uniqueness just proved the
relative compact break for \(V'\) is at most \(k\). Since
\(S'>3k\), Step~2 identifies this break with the least
arithmetic inducing break \(d\) of \(V'\). We have \(d\ge j\),
since a smaller quadratic character would descend below \(k\)
and give a smaller self-twist of \(Y\).

Put \(\eta=\omega_{P/F}\circ N_{P'/F}\), of height at most \(j\)
by restriction. In the calculation of \eqref{calc:140d} over \(P'\)
use \(\chi\) of height \(k\) and this \(\eta\). The two increments
have grades at least \(B=S'-2k,\ B'=S'-2j\), respectively.
The cross norms are killed since
\[
 B>k,\quad B+d>2j,\quad B'+d>2k .
\]
The label correction is trivial since \(B+B'\ge(S'+1)/2\)
and \(B+B'-S'+d>0\). Thus multiplicativity holds for this
pair even at \(d=k\). Choosing \(\chi\) as above with unramified
quadratic conjugate quotient excludes \(V'\eta\simeq (V')^\sigma\)
by the same sign \((-1)^{S'}=-1\), with \(\sigma\) now acting on
\(P'\). Hence \(V'\eta\simeq V'\). The eigenspaces give induction
from \(D=PP'\), and \(j\le d\le\Sw_{P'}\eta\le j\).

Write \(\theta\) for the resulting character of \(D\). Reversing
the tower gives \(V=\Ind_{D/P}\theta\) up to conjugacy by
restriction. The relative break is \(b=2k-j\) by transitivity
of the different. Put \(S=s-2j\), so \(\Sw_D\theta=S-b\).
For the involution \(\tau\) over \(P\), the odd-grade calculation
of \eqref{calc:129b} gives
\[
 \Sw_D(\theta^\tau/\theta)=S-2b=s-4k=:r>k .
\]
When \(r\ge b\), no quadratic self-twist of \(V\) below \(b\)
is possible. Its restriction to \(D\) would have to be trivial
or this quotient, whereas restriction below \(b\) preserves the
break and is injective. When \(r<b\), the quotient is fixed and
inverted by \(\tau\), hence quadratic. It descends below \(b\)
to a quadratic self-twist of \(V\) over \(P\). Its field
\(D^\flat/P\) has break \(r\), and its inducing character has
Swan \(S-r\). Since \(S>3r\), Step~2 gives relative compact
break \(r\). In this case the old field \(D/P\) cannot be the
relative compact field. The input to the compact construction
is the rank-two correspondent of \(V\) in either tower.

In particular, for odd \(s>10e\), \eqref{calc:129a} excludes primitive quartic
parameters, and every quadratic inducing field satisfies \eqref{calc:140a}.
Choosing one of least break if available, we obtain either the
intrinsic block of relative compact break \(l>j\), or induction
from an equidistant quartic of wild different \(3j\) with \(5j<s\).
If no quadratic inducing field exists, imprimitivity gives a
quartic inducing field without a quadratic intermediate. Its three
increments are \(u=w/3<2e\), again with \(5u<s\). These alternatives
do not by themselves give the scalar comparison when \(s<6j\).

\proofstep{5}{The arithmetic lines in the equidistant alternative}\hypertarget{proofstep:4049388}{} 

Let \(D/F\) be an equidistant quartic in this alternative,
\(w=3u,\ s>10e,\ 5u<s\). The normal closure \(L/F\) has a sole
positive upper break \(u\), and \(L/D\) is tame. For the case
without a quadratic intermediate this is the primitive-field
ramification calculation. In the tower case let \(\xi\) be the
character of \(D/P\), of height \(u=j\). Then
\(\xi^\sigma/\xi\) is trivial on \(U_P^1\) because
\(\sigma(y)/y\in U_P^{j+1}\) on that group. Thus it is either
trivial or unramified quadratic. Hence \(L/D\) is trivial or
unramified quadratic, and the two tower breaks \(j,j\) give
the sole positive upper break \(j\) by the subgroup theorem.
Here \(j\ne 2e\), since even \(2e\) cannot be a quadratic break
over \(P\) of absolute ramification index \(2e\).

Let \(\theta\) have Swan \(s-w\) on \(D\), with coefficient
\(\beta\) over the raw trace character on the true midpoint.
Over \(L\) the four conjugate pullbacks of \(\theta\) differ
pairwise by characters of Swan
\begin{equation}\label{calc:140e}
\fitmath{.86\linewidth}{e(L/D)(s-w-u).}
\end{equation}
Indeed set \(t=e(L/D)\). The raw character on \(L\) has conductor
exponent \(1-tw\). For \(v_L y\ge t(s-w-u)\) the linear term
of the norm increment reaches the true midpoint by
\(s-w>2u\), and all higher terms are killed since
\(2(s-w-u)>s-w\). Thus the ratio is ordinary there at the
difference of two conjugates of \(\beta\), of exact grade
\(t(-s+u)\) by normalization to a uniformizer. This gives \eqref{calc:140e}.
The break descends to upper number
\((s-u)/4\) over \(F\), since the sole positive upper and lower
breaks of \(L/F\) are \(u\) and \(tu\), respectively. Consequently
\(W_F^{(s-2e)/4}\)
lies in all the normal-closure subgroups and still distinguishes
the four characters, because \(u\le2e<(s-2e)/4\).
The four lines are intrinsic and permuted transitively. This proves
irreducibility and recovery of the arithmetic field and character.
A quadratic self-twist of height at most \(2e\) fixes each line
and hence comes from a quadratic subfield of \(D\), as in \eqref{calc:134a}.

For clarity the two arithmetic alternatives are disjoint.
An equidistant character induction with a quadratic block field
\(P\) would have \(P\subset D\) by the preceding line recovery.
It follows that the first and relative arithmetic breaks both equal
\(j=u\). The inducing representation over \(P\) is the corresponding
relative character induction, up to conjugacy, by restriction.
Since \(s-2j>3j\), the determinant calculation following
\eqref{calc:140b} applied at this inducing field gives relative compact
break \(j\). It needs no distance bound on the quartic.
This excludes the strict inequality \(l>j\). Conversely a block
of odd Swan \(S=s-2j\) with \(s>5j\) induces irreducibly since
\(S/2>j\), the resulting unique slope is \(s/4\), and each
constituent has integral Swan.
\end{proof}

\begin{proposition}[The compact partition by conjugate increments]\label{calcs:D2.20}
At odd \(s>10e\), every quartic compact class admits an adapted presentation for which either all conjugate increments are equal to \(u<2e\), or they are \(u,u,l\) with \(l>u\). In the latter case the strict closest pair determines the quadratic intermediate field of break \(u\). These alternatives are intrinsic; this partition alone does not extend the factor comparison to the new ranges.
\end{proposition}
\begin{proof}
Suppose \(s>10e\) is odd and \(n=(s+1)/2\). In a totally ramified
quartic call \(u\) the least of the three conjugate increments of
a uniformizer. There are two alternatives.

\noindent\(\bullet\)\enspace In an equidistant field all increments are \(u\), and \(w=3u\).

\noindent\(\bullet\)\enspace Otherwise the increments are \(u,u,l\) with \(l>u\). A strict
  closest pair gives the quadratic intermediate \(P/F\) of break
  \(j=u\), and \(D/P\) has break \(l\).

Indeed the equal-sized blocks in the ultrametric partitions give
the second assertion by different transitivity. In the first case
\(u<2e\) by the primitive-field bound or because an equidistant
tower would have both breaks \(u\), precluding even \(u=2e\)
over its first quadratic field. Thus always
\begin{equation}\label{calc:140f}
\fitmath{.86\linewidth}{u\le2e,\qquad s>5u,\qquad
   a(u)=\lfloor3u/2\rfloor,\qquad n+a(u)>4u.}
\end{equation}
For the last inequality \(3u\) is integral. The strict condition
\(s>5u\) absorbs the possible half-grade loss.

Require that the compact field label be ordinary at the defining
coefficient on \(U_D^{n-a(u)}\). Every compact class has such a
presentation. On such presentations the alternative is intrinsic.
In the equidistant case the defining field itself is intrinsic. In
the other case \(P\) is intrinsic, and over \(P\) the normalized
uniformizer polynomials agree to relative weight
\begin{equation}\label{calc:140g}
\fitmath{.86\linewidth}{m+\lfloor j/2\rfloor+2,\qquad m=n-j .}
\end{equation}
This is precisely the weight from \eqref{calc:140c}. The assertion concerns the coefficients. The two field labels
must still be compared.

\proofstep{1}{Two successive adaptations}\hypertarget{proofstep:4054390}{} 

We first apply \eqref{calc:116a} with
\(a_1=\min(2e,\lfloor w/2\rfloor)\). The original discrepancy
on grade \(n-a_1\) is additive by \(2(n-a_1)\ge n\) and
\(2(n-a_1)>s-w\). The last-column displacement starts at
grade \(n+4\) and its paired annihilator is grade \(n+a_1+4\).
Both trace errors are positive by the same inequalities.
Differentiating the new polynomial shows that \(w\) is unchanged
if \(w<n\), and is at least \(n\) otherwise. Thus the value of
\(a_1\) is unchanged even if the field changes.

Relabel the different \(w\). If \(a_2=\min(3e,\lfloor w/2\rfloor)\)
exceeds \(a_1\), then \(a_1=2e\). We use the pairing a second time
with displacements of grade at least \(n+a_1+4\). The discrepancy
on grade \(M=n-a_2\) is additive and trivial on grade \(n-a_1\)
because
\(2M\ge n-a_1,\qquad 2M>s-w .\)
For \eqref{calc:116d} the two trace error grades are now at least
\(1+M+2a_1,\ 1-n+a_1+2M\), both positive. The inverse expansion
in \eqref{calc:116e} still has error of grade at least \(2n-s=1\).
The paired annihilator at \(n-a_1\) is exactly \(n+a_1+4\),
and that at \(M\) is \(n+a_2+4\). Thus this change makes the
label ordinary on \(U_D^M\). Since \(n+a_1>6e\), the second
change preserves \(\min(w,6e)\). In the final field
\(a(u)\le\min(\lfloor w/2\rfloor,3e)=a_2\), giving existence.

\proofstep{2}{Recovering the quartic field alternative}\hypertarget{proofstep:4055732}{} 

Compare two such presentations of the same compact class,
ordering \(u\le u'\), and set \(a=a(u)\). Their field labels
are both ordinary in grade \(n-a\). By \eqref{calc:111c} the normalized
uniformizer polynomials agree to weight \(n+4\). Compare the
transported labels by \eqref{calc:116d}--\eqref{calc:116e} first at
\(n-\min(2e,a)\), then at \(n-a\). Compact separation identifies
the transported label at the second coefficient. Here the first shift \(a_0=\min(2e,a)\) satisfies
\(2a_0\le n\) and the second satisfies \(2a\le n+a_0\).
Thus the same two trace estimates as above give
\begin{equation}\label{calc:140h}
\fitmath{.86\linewidth}{v_{D'}p_b(b')\ge n+a+4>4+4u}
\end{equation}
for the normalized uniformizers \(b,b'\) and the first quartic
polynomial \(p_b\).

Some root of \(p_b\) is closer to \(b'\) than grade \(1+u\).
If the first field is equidistant, Krasner gives field equality
up to conjugation. Thus the second field is equidistant as well.
Otherwise the close roots are exactly one pair and the stabilizer
of \(b'\) preserves it. Hence \(P\subset D'\) with a suitable
embedding. An equidistant \(D'\) would have \(u'=j\), since
every quadratic intermediate then has that break. For a second
strict closest-pair presentation the other possible quadratic
subfields, in the biquadratic case only, have break
\((l'+u')/2>u'\), so the field just found must be its
closest-pair intermediate. In either case \(u'=u=j\).
The two distant factors each contribute \(1+j\) to \eqref{calc:140h}.
The relative quadratic evaluation therefore has grade at least
\(n+a-2j+2=m+\lfloor j/2\rfloor+2\), proving \eqref{calc:140g}.
As this exceeds \(2j+2\), derivative comparison preserves the
condition that the relative break exceeds \(j\), excluding an
equidistant second field. Conversely \eqref{calc:140g} for the same \(P\)
and relative break \(>j\) implies \eqref{calc:140h} by the two distant
factors. This proves the partition and both precision assertions.

Thus in the strict closest-pair case the compact adapted grade
\(n-\lfloor3j/2\rfloor\) is exactly \(m-\lfloor j/2\rfloor\)
on the relative rank-two side. In the equidistant case the
compact grade \(n-\lfloor3u/2\rfloor\) is the true arithmetic
midpoint for a character of Swan \(s-3u\). These statements
compare precisions. They do not authorize identification of
the field characters, or even the same coefficient on
the two sides before computing the scalar discrepancy.

For the strict closest-pair family, Proposition~\ref{calc:130}, \eqref{calc:136a} and the block
part of Proposition~\ref{calcs:D2.16} already give the comparison if \(s>6j\).
For \(5j<s\le6j\) the scalar pullback in \eqref{calc:130d} can meet the
boundary of its ordinary group, since \(h+|s-4h|>3j/2\)
is no longer assured. For equal increments the part outside
Proposition~\ref{calc:131} needs a new treatment of the fourth norm term. In \eqref{calc:122e}
the uniform estimate \(4\lceil(s-w)/2\rceil>s\) used to
discard its variation can fail when \(s\le 2w=6u\).
These are failures of the estimates. No failure of the desired
matching is inferred.
\end{proof}

\subsection{The trace shift and the inverse for strict pairs}

\begin{proposition}[The strict-pair scalar construction above five times the first break]\label{calcs:D2.21}
Let \(D/P/F\) be a totally ramified quadratic tower with
breaks \(l>j\) and \(j\), and let \(s>5j\) be odd.
At a fixed relative coefficient \(\beta\) of grade \(-s\)
use labels ordinary at grade \(M\) below. Shifting the
relative trace by \(D_0\) gives a bijection onto the quartic
labels with the prescribed restriction \eqref{eq:calculation-79} at
the new coefficient. It preserves determinants, signed scalar
factors and unramified quadratic inducing tests. For \(s>6j\)
the prescribed restriction is ordinary at \(M\).
\end{proposition}
\begin{proof}
Assume $s$ odd, $l>j$ and $s>5j$, with the quadratic
fields and actual ordinary labels of Proposition~\ref{calcs:D2.19}.
We first use the calculation of Lemma~\ref{calcs:D2.22}
and Proposition~\ref{calc:142a} below for \(5j<s<6j\).
Their proofs proceed from the relative rank-two formulas and
the ordinary compact law. We check here which estimates allow
the same calculation for \(s>6j\). Passage to classes is
separate from this fixed-coefficient assertion. Use the trace
shift \eqref{calc:141b} and cubic character \eqref{calc:142d} with

\begin{equation*}
\fitmath{.987\linewidth}{n=(s+1)/2,\quad m=n-j,\quad r=s-4j,\quad R=n-2j,\qquad
 M=\begin{cases}m-\lfloor j/2\rfloor& s<6j,\\ m&s>6j.\end{cases}}
\end{equation*}
Thus $j<M\le r<2R=r+1$ and $2M>s-w$ for $w=2j+l$.
Indeed for $s<6j$ we have $2M=r+j+1+(j\bmod2)$
and $r-j=s-5j\ge1+(j\bmod2)$ by parity. For $s>6j$,
$2M=r+2j+1$ and $r>2j$, so no relative adaptation is needed.
For scalars we use \eqref{calc:130b},
\eqref{calc:130c}, the weighted derivative rule of \eqref{calc:130h},
\eqref{calc:136g}--\eqref{calc:136k},
the ordinary endpoints and quadratic lifting. Where other
tests require the explicit labels in Proposition~\ref{calcs:D2.9} or \eqref{calc:136a}, we retain
their proofs or transport the labels as below.

\proofstep{1}{Root quotients in the two scalar ranges}\hypertarget{proofstep:4060140}{}  Normalize the relative source as in \eqref{calc:130a} by multiplication of the raw coefficient by \(\pi_P^j\) and the valuation sign \(\kappa(-1)\). For \(h>j\), the relative scalar height is \(2h-j\) and its order against \(s-2j\) is determined by \(4h-s\). Below that transition the odd valuation sign cancels \(\lambda_{P/F}^2=\kappa(-1)\). Above it the field valuation is even and induction applied to \(\chi_P\) gives exactly the squared ratio in \eqref{calc:141d}. In particular the \(2U\) there is needed even though the quadratic character itself disappears on squaring. With \(H=\max(s,4h),\ k=|s-4h|,\ b=(r+k)/2\), the margin of \((b+l)/2\) over \(h-j/2\) is at least \((l-j)/2>0\), and that of \(b+j\) is positive since \(H\ge4h\). In \eqref{calc:141f} the two errors are \(>-j\) by \(b>j/2,\ l>j\). The last two substitutions use \(3b-H\ge s/2-6j\). In \eqref{calc:141g} subtracting \(cpN_c\) from the numerator in parentheses leaves
\(Ap^2-2A^2+2cAp+6Ac^2-p^2c^2\);
the relative gain is at least \(2j\) since \(2l>2j,\ 4e\ge2j\). This verifies the cubic and the sign of \eqref{calc:141c}. For \(0<h\le j\) both displacements have grade at least \(r\ge M\). The four norm increments exceed \(4h\) by the trace and second-minor gains and \(r>j\). These checks require no upper bound on \(s\).

\proofstep{2}{Transporting field characters at revised precision}\hypertarget{proofstep:4061469}{}  In Step~1 of the proof of Proposition~\ref{calc:142a} replace \(2r\) as a product precision by \(D=r+\min(r,2j)\). This follows from the displayed absolute polynomial difference there. One has \(D\ge M,\ D>2j,\ D-s+w>0\). Thus the field character transports, and the unit calculations modulo grade \(2j\) remain valid. For \eqref{calc:142b} one only needs the logarithmic derivative through grade \(j\): an error of grade \(j\) or more gives \(P\)-grade at least \(-2j+(l+j)/2>-j\). This avoids any assumption \(M\le w\).

If \(M\le2j\) use \eqref{calc:142c}--\eqref{calc:142f} as written. In particular \(e_1(b)\) has grade at least \(r+M\ge2M\); the errors with a factor two have sufficient grade. In the pair identity the \(P\)-grades of \(V^2\) and \(AU^2\) have different parity, still true after replacing \(V\) by \(V-D_0r_{g_2}\). The remaining phase is exactly \(\psi_P(pD_0r_{g_2})\). The Newton identity in \eqref{calc:142d} uses only the bounds in the first paragraph. If \(M=m>2j\), it suffices to use \eqref{calc:142c} with \(g=0\), since both the character so obtained and the prescribed correction are then trivial at \(M\). Here \eqref{calc:136g}--\eqref{calc:136i} hold also for \(l\ge2j\), because \(\partial(y-\beta)\ge-s+l/2\) and \(2l>2j\). In \eqref{calc:136j} the even grades above \(r+2j=2m-1\) reach \(2m\), giving \(\partial e_1(z)\ge m\). Equation \eqref{calc:136k} kills the pair phase, and the same Newton identity kills the cubic difference. Thus the character on all endpoints exists in either range. The proof with the two conjugate endpoints in \eqref{eq:calculation-79} uses exactly this \(g=0\) relation and the product precision \(D\), so it gives the unsquared unramified comparison with the indicated valuation sign.

For \(M=m>2j\), the terms in \eqref{eq:calculation-79} have
\(\partial\)-grades at least \(M-4j\) for \(D_0g_0,D_0Ag_2\)
and \(l+M/2-4j\) for \(D_0p r_{g_2}\), all \(>-2j\).
Thus the raw \(P\)-character kills the discrepancy. In both
ranges \(\phi\) preserves ground scalars, and the derivative
and cubic corrections kill them. This proves the determinant
assertion with the sign normalized as in Proposition~\ref{calc:130}.

The inverse on labels is still a strict contraction. For \(R<L\le M\), a change trivial at grade \(L\) changes the correction by a character trivial at \(2j\) by the relation just proved. If \(L>2j\) this already suffices. Otherwise the partial fraction calculation of \eqref{eq:calculation-79} has multiplier of grade at least \(2+r-2L-w\), which paired with grade \(L-1\) gains \(1+r-L>0\) after the trace. The two components before the norm have margins at least \((1+k)/4+(m-L)/2\) over \(h-j/2\), so the mixed term disappears by the trace gain. The ordinary character input exists since \(2M>s-w\); starting from it the successive quotient corrections reach the desired label. No equality of fields is inferred from agreement of scalar factors alone.

\proofstep{3}{Stability and recovery of classes}\hypertarget{proofstep:4064008}{}  For \(5j<s<6j\) the stability proof below is needed because the first polynomial comparison need not recover \(P\). The identity \eqref{calc:143c} is the product of \(B-CA\) and \(B-C\bar A\) with its sign reversed. If \(t<W\), every term except \(W+L-2j\) in the bound for \([\Delta R]\) is \(>t\), proving \eqref{calc:143b}. Common \(U,V\) in \eqref{calc:143d} exist by trace duality with the valuation basis \(1,A\), even when \(P\) changes. For arbitrary representatives the capped relative variation \(d_0=\min(2(W-3j),2j)\) suffices. At \(W\le4j\) the smallest margins in \eqref{calc:143f} are at least \(s+W-8j\) and \(3s+W-18j\), both strictly positive. Thus the pairing improves the precision at each step before applying \eqref{calc:140h}.

For this use at a fixed first break \(j\), the comparison
of two already adapted presentations in \eqref{calc:140h} needs only
\(s>5j\). Indeed take successive shifts \(j\) and
\(a=\lfloor3j/2\rfloor\). The required trace inequalities
are \(2j\le n,\ 2a\le n+j\), and \(n+a>4j\) follows
by parity. The absolute bound \(s>10e\) in
Proposition~\ref{calcs:D2.20} gives a partition covering all compact
classes at once. It is unnecessary for the prescribed
restriction at one coefficient.

For \(s>6j\), the target discrepancy on \(M=m\) is trivial. An adapted strict-pair class is already ordinary there. Conversely an ordinary presentation there agrees with an adapted one after a change of excess at least \(n+j>4j\), by the companion argument at \eqref{calc:116a} starting at shift \(j\), since \(w>3j\). This preserves \(P\) and the strict inequality for the second break. Two such ordinary presentations of the same class agree to excess \(W_1=n+j\). The two distant factors give relative excess \(W_1-2j=m\). Adding or removing \(D_0\) at relative excess \(r\ge m\) respects it. Thus exactly the last argument of \eqref{calc:143a} identifies the two relative types and gives both directions of the inverse. In particular the output at \(\alpha\) can be transported to \(\beta\) in this range: the shift of the absolute polynomial has excess at least \(r+2j\ge n+j\). At this common coefficient the centre and all signed scalar endpoints determine the label. For lower scalar translates in \eqref{calc:143h}, \(b\ge n-2j,\ l>j\) give \(d=m\) in the new range, and \(d+\min(d,2j)=m+2j>n\). This replaces the bound \(n\le3j\) used there for the smaller range.
\end{proof}

\begin{lemma}[The relative trace shift below the first-break cutoff]\label{calcs:D2.22}
For a strict quadratic pair with \(l>j\) and odd \(5j<s<6j\), displacement of the relative trace gives the scalar comparison with its cubic correction. The formula retains the field-character values at the small endpoints; those values may be expanded by the ordinary law only when the quartic label is ordinary at the required earlier grade.
\end{lemma}
\begin{proof}
Let the ramified quadratic \(P/F\) have break \(j\). For the
given odd \(s\), use the notation
\begin{equation}\label{calc:141a}
\fitmath{.86\linewidth}{5j<s<6j,\qquad l>j,\qquad
  r=s-4j,\quad n=(s+1)/2,\quad m=n-j,\quad
  M=m-\lfloor j/2\rfloor,\quad R=n-2j .}
\end{equation}
Thus \(j<r<2j,\ m\le2j,\ R=(r+1)/2,\ j<M\le r\).
We use the rank-two type over \(P\) with raw coefficient \(\beta\)
and field \(D/P\) of break \(l\), label \(\Lambda'\) ordinary
on grade \(M\), including the usual unramified sign separately
as in Proposition~\ref{calc:130}. Write \(p=\Tr_{D/P}\beta\),
\(A=N_{D/P}\beta\), and keep \(d,D_0=-N_{P/F}d\) from \eqref{calc:130b}.
On the compact quartic side take the root \(\alpha\) of
\begin{equation}\label{calc:141b}
\fitmath{.86\linewidth}{X^2-(p+D_0)X+A,\qquad D_*=P(\alpha),\qquad
       N_c=A+pc+c^2,\qquad N_c^*=N_c+D_0c .}
\end{equation}
Here and below \(\partial=4v_F\) on the algebraic closure.
The two monic quadratic polynomials have roots of grade \(-s\),
since \(\partial A=-2s,\ \partial p\ge-s+l\) and
\(\partial D_0=-4j=-s+r\). Thus both fields are totally ramified
quadratic over \(P\), and the second relative break is at least
\(\min(l,r)>j\) by the derivative at a normalized uniformizer.
Both fields are quartic over \(F\) and are generated there by
the indicated elements of odd grade.

For a ground scalar character \(\chi\) of positive height \(h\)
take an ordinary coefficient \(c\) of grade \(-h\) over \(F\).
For \(h>j\) put \(c'=c+\Delta\) as in \eqref{calc:130b}.
The same choice works for \(0<h\le j\) as an ordinary coefficient
of \(\chi_P\) in the raw trace character on \(v_Py>h/2\).
Indeed the trace and norm of \(y\) reach the ground ordinary
ideal, and \(h/2\ge h-j/2\). The proof of \eqref{calc:130b} for the
norm phase then applies. For a tame or unramified scalar put
\(c=c'=\Delta=0\). Write \(I=1\) when \(4h>s\), and \(I=0\)
otherwise. Put
\begin{equation*}
\fitmath{.987\linewidth}{z=\Delta/(\beta+c),\qquad
 L_3(z)=\Lambda'(1+z)\psi_D(-\beta z-\beta z^3).}
\end{equation*}
The following is the exact induced scalar root divided by
the compact scalar root for any ordinary quartic label \(\Lambda\)
at \(\alpha\):
\begin{equation}\label{calc:141c}
\fitmath{.86\linewidth}{{\frac{\Lambda(\alpha+c)}{\Lambda'(\beta+c)}
 L_3(z)^{-1}\,
 \psi_P\left(-(1-I)D_0-\frac{D_0pc}{N_c}\right).
 }}
\end{equation}
No initial agreement on \(P^\times\) is needed.
This is an endpoint identity. Extending the prescription to a multiplicative label and identifying its ordinary grade are separate steps.

\proofstep{1}{The upper ground multiplier}\hypertarget{proofstep:4069010}{} 

For \(h>j\) take a ground ordinary coefficient \(a\) of
\(\kappa=\omega_{P/F}\), so that
\(v_F(a-D_0)\ge-j/2,\ v_FD_0=-j\) by \eqref{calc:130c}.
The exact Tate ratio in the upper case is
\begin{equation*}
\fitmath{.987\linewidth}{\frac{w_F(\chi\kappa)}{w_F(\chi)}
       =\psi_F(a)\chi(1+a/c)^{-1}\kappa(c+a)^{-1}.}
\end{equation*}
In the odd-height case this follows from the one-coset formula.
For even \(h\) the two residual sums are identical because
\(\kappa(1+x)=\psi_F(ax)\) already on grade \(h/2>j/2\).
The induction identity and the normalization of the two upper
scalar arguments therefore give the extra factor
\begin{equation}\label{calc:141d}
\fitmath{.86\linewidth}{\begin{aligned}
 B&=\left(\frac{w_F(\chi\kappa)}{w_F(\chi)}
                    \chi_P(c'/c)\right)^2\\
  &=\psi_F\left(2\Tr_{P/F}\Delta+
       2N_{P/F}\Delta/c+(\Tr_{P/F}\Delta)^2/c\right).
 \end{aligned}}
\end{equation}
To verify this put \(T=\Tr_{P/F}\Delta\),
\(U=N_{P/F}\Delta/c\). We have
\(v_F T\ge-h/2,\ v_F(U+D_0)\ge-j/2\) by the trace ideal and
\(N_{P/F}r_c/c\in U_P^j\) in \eqref{calc:130b}. Hence \(v_F(U-a)\ge-j/2\)
since \(v_F(2D_0)\ge-j/2\). The ground argument in the unsquared
character ratio is
\begin{equation*}
\fitmath{.987\linewidth}{\frac{N_{P/F}(c'/c)}{1+a/c}=1+x,\qquad x=(T+U-a)/(c+a),
                   \qquad v_F x\ge h/2 .}
\end{equation*}
Its square is in the ordinary group of \(\chi\). Thus the
exponent in \eqref{calc:141d} is \(2a+c(2x+x^2)\). Replacing \(c/(c+a)\)
by one in the linear term costs an error of grade at least
\(e+h/2-j>0\). In the quadratic term the denominator change gains
\(h-j>0\), and dropping \(U-a\) gains at least \((h-j)/2>0\).
This proves \eqref{calc:141d}. In particular one must keep the linear \(2U\)
term also for \(j=2e\).

\proofstep{2}{Relative trace and norm calculation}\hypertarget{proofstep:4070865}{} 

For \(h>j\) put
\begin{equation*}
\fitmath{.987\linewidth}{H=\max(s,4h),\quad k=|s-4h|,\quad b=H-2h-2j=(r+k)/2,\quad
 E=\Delta^2-D_0c .}
\end{equation*}
Then
\begin{equation*}
\fitmath{.987\linewidth}{\begin{gathered}
 \partial z\ge b\ge R,\quad
 v_P N_c=v_P N_c^*=-H,\quad v_P(D_0c/N_c)=b,\\
 v_P E\ge-2h-j,\quad
 v_P(p+2c)\ge(-H+l)/2 .
 \end{gathered}}
\end{equation*}
The relative scalar argument, before the upper denominator
correction in \eqref{calc:141d}, is
\begin{equation*}
\fitmath{.987\linewidth}{\frac{N_{D/P}(\beta+c')}{N^*_c}
       =1+\frac{(p+2c)\Delta+E}{N_c^*}.}
\end{equation*}
The two increments have \(P\)-grades at least \((b+l)/2\)
and \(b+j\), respectively, both strictly above \(h-j/2\).
Thus \(\chi_P\) on this argument has the ordinary phase at
\(c'\), for the raw trace character.

As in \eqref{calc:130d}, the full field values in the upper formula are
at \(\beta+c'\) and \(\alpha+c\). The scalar arguments there are
normalized by \(c'\) and \(c\), giving exactly the additional
\(\chi_P(c'/c)^2\) in \eqref{calc:141d}. The conductor normalization of the
relative additive character cancels its full central-character
factor. Below the transition the induction constant cancels
the prescribed unramified sign, and above it the field argument
has even valuation. The additive differences are
\(\psi_P(-D_0+2(1-I)\Delta)\). Factoring out
\(\Lambda(\alpha+c)/\Lambda'(\beta+c)\) and
\(\Lambda'(1+z)^{-1}\psi_D(\beta z)\), the remaining ratio is
\begin{equation}\label{calc:141e}
\fitmath{.86\linewidth}{\begin{aligned}
 &\psi_P\left(-D_0+2\Delta-\Tr_{D/P}(\beta z)
         -c'\frac{(p+2c)\Delta+E}{N_c^*}\right)\\
 &\hspace{40mm}\cdot\psi_F\big(I(2U+T^2/c)\big).               
 \end{aligned}}
\end{equation}
Here \(2T\) from \eqref{calc:141d} accounts for the displayed \(2\Delta\)
in the upper case as well.

Below the transition \(v_P(c'E/N_c^*)\ge-j+k>-j\).
Above it \(c'E/N_c^*\) can be replaced by \(E/c\), since
\(v_P(E/c)\ge-j\) and \(cc'/N_c^*\) is in \(U_P^1\).
The resulting extra upper multiplier is
\begin{equation*}
\fitmath{.987\linewidth}{\psi_P(-E/c)\psi_F(2U+T^2/c)
       =\psi_F(2D_0+4U)=\psi_P(-D_0),}
\end{equation*}
using \(\Tr_{P/F}(\Delta^2)=T^2-2N_{P/F}\Delta\)
and \(v_F(4(U+D_0))\ge2e-j/2>0\).
On the other hand \(2\Delta-\Tr_{D/P}(\beta z) =c(p+2c)\Delta/N_c\). The remaining terms involving \(\Delta\)
in the first phase of \eqref{calc:141e} therefore combine exactly to
\begin{equation}\label{calc:141f}
\fitmath{.86\linewidth}{-\frac{(p+2c)\Delta^2}{N_c^*}
       +\frac{D_0c^2(p+2c)\Delta}{N_c N_c^*}.}
\end{equation}
In the first term replace \(\Delta^2\) by \(D_0c\) and \(N_c^*\)
by \(N_c\). The errors have \(P\)-grades at least
\(-j+l/2,\ -2j+l/2+b\), both \(>-j\).
The part \(-2D_0 c^2/N_c\) now vanishes below, and gives
\(-2D_0\) above, since \(v_P(2D_0)\ge-j\). Together with
the two upper constants \(-D_0,-D_0\) this gives \(-4D_0\),
killed by \(\psi_P\). The lower constant remains \(-D_0\).
In the second term of \eqref{calc:141f} replace \(N_c^*\) by \(N_c\)
and \(p+2c\) by \(p\). Indeed the term with the full trace
has \(P\)-grade at least
\((3b-H+l)/2\ge(s/2-6j+l)/2>-5j/4 .\)
The denominator change gains \(b>j/2\), and the contribution
with \(2c\) satisfies the same bound with \(4e\ge2j\) in
place of \(l\), making its grade \(>-j\).

Finally
\begin{equation}\label{calc:141g}
\fitmath{.86\linewidth}{\psi_P\!\left(\frac{D_0c^2p\Delta}{N_c^2}\right)
                         =\psi_D(\beta z^3).}
\end{equation}
In fact the numerator of the relative trace of \(\beta z^3\)
over the denominator \(N_c^3\) is
\begin{equation*}
\fitmath{.987\linewidth}{\Delta^3\big(Ap^2-2A^2+3cAp+6Ac^2+pc^3\big).}
\end{equation*}
Replacing the parenthesis by \(cpN_c\) makes an error of
\(\partial\)-grade at least \(-4H+2j\). After multiplying by
\(\Delta^3/N_c^3\) the bound is \(-H+3b+2j>-2j\),
since \(3b-H\ge s/2-6j\). Replacing \(\Delta^2\) by \(D_0c\)
gains \(2j\) in \(\partial\) relative to the bound \(-H+3b+l\).
This proves \eqref{calc:141g}, and \eqref{calc:141e} now yields \eqref{calc:141c}.

For \(0<h\le j\) the same formula follows more directly.
Here \(c'\) has raw \(P\)-grade at least \(-h-j\).
Both \(c/\alpha\) and \(c'/\beta\) have \(\partial\)-grade
at least \(r\ge M\). On \(D\) the relative label is ordinary
there. For an arbitrary ordinary quartic label on \(D_*\) keep
its full value at \(\alpha+c\), without expanding it.
The norm increments in the two ground scalar factors have
ground grade \(>h\). Indeed the first and third terms gain
\(w>3j\) or \(w_*>3j\), the second gains \(2j\) by \eqref{calc:135f},
and \(r>j\) controls the fourth. Also \(\partial z\ge r\),
so \(L_3(z)=1\), and
\(v_P(D_0pc/N_c)\ge-2j+(l+s-4h)/2>-j\).
Here \(c'\) need not be a leading coefficient. On the
relative matrix group of grade \(m\), the determinant
increment has \(P\)-grade at least \(\lceil m/2\rceil>h/2\).
Its quadratic term has grade at least \(m\), and
\(m+v_Pc'\ge m-h-j>-j\). Thus the relative compact
twist has coefficient \(\beta+c'\) even if the height of
\(\chi_P\) drops. The additive \(2(c'-c)\) cancels the
relative endpoint displacement. Thus \eqref{calc:141c} holds for these scalars and directly
at \(c=0\). If the quartic label is ordinary at \(M\), both
small endpoints can of course be expanded.
\end{proof}

\begin{proposition}[Multiplicativity and inversion of the shifted-trace prescription]\label{calcs:D2.23}\label{calc:142a}
In the strict-pair range \(5j<s<6j\), the shifted-trace prescription extends multiplicatively and gives a bijection between arithmetic labels and compact labels with the prescribed restriction on the displaced polynomial. The cubic correction and the small endpoint terms are part of that restriction.
\end{proposition}
\begin{proof}
Keep \eqref{calc:141a}--\eqref{calc:141c}. The prescription making \eqref{calc:141c} one gives
a bijection on labels, with the following precise compact
restriction. For \(g(X)=\sum_{i=0}^3 g_i X^i\) over \(F\)
with \(v_{D_*}g(\alpha)\ge M\), choose \(r_{g_2}\in P\)
as in \eqref{calc:130b} for the ground element \(g_2\), zero if \(g_2=0\).
The square-root construction in \eqref{calc:130b} works in every grade.
Then the image is exactly the labels with
\begin{equation}\label{eq:calculation-79}
\fitmath{.86\linewidth}{\frac{\Lambda(1+g(\alpha))}{\psi_{D_*}(\alpha g(\alpha))}
  =\mathcal E_\alpha(g)
  :=\psi_P\!\left(D_0\big(p r_{g_2}-g_0+3A g_2\big)\right).}
\end{equation}
The character is ordinary at the required matrix grade \(n\).
It is important to keep the discrepancy on grade \(M\).

\proofstep{1}{Transport of field characters}\hypertarget{proofstep:4077168}{} 

Let \(\phi\) send \(g(\alpha)\) to \(g(\beta)\) in the
two power bases. It preserves valuations. If \(P_*,P_\beta\)
are the monic absolute polynomials, their difference has
weight at least \(-4s+2r\) for \(X\) of grade \(-s\).
Indeed writing \(q=X^2-pX+A\), this difference is
\(-D_0 X(q+q^\sigma)+D_0^2 X^2 .\)
The three coefficients of \(q+q^\sigma\) have excess at least
\(2j\) over their respective weights, by the trace ideal on
\(P/F\), and \(2j>r\). Thus \(\phi\) respects products
relatively modulo grade \(2r\) by monic polynomial division
with the weighted bound. The same holds for inverse elements
by multiplying through. For any \(\Lambda'\) as in \eqref{calc:141a},
\(2r\ge M\) and \(2r-s+w=r+l-2j>0\).
Therefore \(\Lambda'\circ\phi\) is a multiplicative character,
and the same transport works for every character trivial on
\(U_D^M\). The inverse transport for such quotients uses the
reverse basis map.

Write \(T(x),n(x)\) for the derivative and valuation index in
\eqref{calc:130h}, on the \(\beta\)-side, and \([\,\beta\,]\) for the
coefficient of \(\beta\) in the \(P\)-basis \(1,\beta\).
The phase
\begin{equation}\label{calc:142b}
\fitmath{.86\linewidth}{\psi_P\!\left(D_0 n(x)+D_0p[\,\beta\,]T(x)\right)}
\end{equation}
is a character trivial on \(F^\times U_D^M\). Indeed an error
of grade \(M\) in \(T\) has \(\beta\)-coefficient of grade
at least \(s+M\) in \(\partial\)-units, giving final
\(P\)-grade at least \(-2j+(l+M)/2>-j\).
The ambiguity of the index modulo four is harmless. On
\(x=\beta+c\) the coefficient is \(c/N_c\), and one takes
\(n(x)=1-I\). Thus \eqref{calc:142b} transported by \(\phi\) cancels
the last phase of \eqref{calc:141c}.

\proofstep{2}{The cubic at every multiplicative relation}\hypertarget{proofstep:4078890}{} 

It remains to extend \(L_3(z)\) from the scalar endpoints.
Here \(z=0\) at \(c=0\), and \(L_3(z)=1\) at all other
shifts of height at most \(j\), since \(v_Dz\ge r\ge M\).
For a list of endpoints of positive heights together with \(\alpha\)
allow signed multiplicities as in \eqref{calc:136f}, and put
\(f(X)=\prod_i(X+c_i)^{m_i}\). Suppose
\begin{equation}\label{calc:142c}
\fitmath{.86\linewidth}{f(\alpha)\in b(1+g(\alpha))U_{D_*}^{2j},\qquad
 b\in F^\times,\quad v_{D_*}g(\alpha)\ge M .}
\end{equation}
The same congruence holds with \(\beta\) since \(2r>2j\).
In the definition \(L_3\) the argument \(z_i\) always uses
\(\beta+c_i\) in its denominator, even though the endpoint
being prescribed is \(\alpha+c_i\).
We prove the identity
\begin{equation}\label{calc:142d}
\fitmath{.86\linewidth}{\prod_i L_3(z_i)^{m_i}
                    =\psi_P(pD_0 r_{g_2}).}
\end{equation}
The triviality at \(g=0\) proves multiplicativity and the cutoff
\(2j\) by the generation in \eqref{calc:107q}. Include every shift of
height at most \(j\) with its \eqref{calc:130b} choice of \(\Delta\)
and \(L_3=1\).
All the square calculations below apply to these shifts too,
since they use only \eqref{calc:130b} and \(k_i=|4h_i-s|\).
Ground coefficients of nonpositive height give trivial increments
modulo \(U^{2j}\) and can be dropped.

We use \(y^2=A\), \(t_i=y/(y+c_i)\) and the notation of \eqref{calc:136g}--\eqref{calc:136k}.
Weighted division now compares the generating series
\(f(y(1+U))/f(y)\) with
\((1+g(y(1+U)))/(1+g(y))\) through degree three
modulo grade \(2j\). Indeed the difference before division is
obtained by subtracting \(b(1+g)C\) in the numerator argument
of \eqref{calc:136g}, and the new terms have nonnegative relative weights.
The comparison remains valid for \(l\ge2j\), since the distance
estimate there uses only \(\partial(y-\beta)\ge-s+l/2\)
and \(2l>2j\). Consequently the three elementary coefficients
have grades at least \(M\), and
\begin{equation*}
\fitmath{.987\linewidth}{e_2(t)+e_3(t)\equiv A g_2
                                  \pmod{\partial\ge2j}.}
\end{equation*}
Indeed the \(g_3\)-terms add with coefficient four and the
denominator error gains \(2M>2j\).

With \(b_i=A Z_i^2+W_i^2\), \eqref{calc:136h} and the binary identities
following it give
\begin{equation}\label{calc:142e}
\fitmath{.86\linewidth}{\partial e_1(b)\ge r+M,\qquad
 e_2(b)\equiv D_0^2 g_2
                         \pmod{\partial\ge2r+2j}.}
\end{equation}
Thus \(\partial e_1(z)\ge M\) by the parity argument of \eqref{calc:136j}
since \(r\ge M\). For the pair sums \(V,U\) of \eqref{calc:136k}, use
\(V^2+A U^2\equiv D_0^2 r_{g_2}^2\) at the second precision
of \eqref{calc:142e}. Both \(V\) and \(D_0 r_{g_2}\) have grade at least
\(r\), so the doubled product is invisible. Parity gives
\(\partial(V-D_0 r_{g_2})\ge r+j\) and
\(\partial U\ge r+j+s\). The trace calculation of \eqref{calc:136k} now
gives
\begin{equation*}
\fitmath{.987\linewidth}{\psi_D(\beta e_2(z))
                        =\psi_P(pD_0 r_{g_2}).}
\end{equation*}
In particular the choice of square-root approximation has no
effect. Directly, two roots agreeing after squaring to relative
\(P\)-grade \(j\) differ relatively to grade at least \(j/2\),
sufficient since \(M,l>j\).

For clarity the individual quadratic polarization formula
\eqref{calc:136b} is unnecessary here. The product of \(1+z_i\) with
multiplicities lies in \(U_D^M\), since the sum has grade
at least \(M\) and \(2R=r+1>M\). Terms of degree at least
four are killed in the \(\beta\)-phase since \(4R-s+w>0\).
The ordinary law leaves
\begin{equation*}
\fitmath{.987\linewidth}{\prod_i L_3(z_i)^{m_i}
       =\psi_D\!\left(\beta\big(e_2(z)+e_3(z)-\sum_i m_i z_i^3\big)\right).}
\end{equation*}
The last two terms cancel in this phase. Newton's identity
writes their difference as \(-2e_3-e_1^3+3e_1e_2\).
We use \(M+2R\ge r+1+M>s-w,\ 3M>s-w\)
and \(\partial(2)\ge2j\). This proves \eqref{calc:142d}, including
negative multiplicities.

\proofstep{3}{The ordinary discrepancy and inverse}\hypertarget{proofstep:4082772}{} 

Take the product of \(\Lambda'\circ\phi\), the transported \eqref{calc:142b},
and the character from \eqref{calc:142d}. This is the required \(\Lambda\).
On \(1+g(\alpha)\) with \(g\) as in \eqref{eq:calculation-79} its value is
\(\psi_D(\beta g(\beta))\psi_P(pD_0r_{g_2})\).
The ratio of the new ordinary phase to the old one is
\begin{equation}\label{calc:142f}
\fitmath{.86\linewidth}{\frac{\psi_{D_*}(\alpha g(\alpha))}{\psi_D(\beta g(\beta))}
               =\psi_P(D_0(g_0-3Ag_2)).}
\end{equation}
Indeed use the relative power traces \(p,p^2-2A,p^3-3Ap, p^4-4Ap^2+2A^2\), changing \(p\) to \(p+D_0\).
For \(g_1\) the term \(2pD_0\) is killed by
\(\partial 2\ge2j,\ l+M>2j\). The term \(D_0^2g_1\)
is ground and has trace of grade at least \(4e+M+s-8j>0\).
For \(g_2\) the changed cubic power of \(p\) has final grade
at least \(M-s+3\min(l,r)\) if all three factors are estimated
by the minimum. More precisely its three terms have grades at
least \(M+2l-4j,\ M+l+r-4j,\ M+2r-4j\). Each is greater
than \(-2j\). For \(g_3\) the terms from the pure fourth
power have grades at least \(M+3\min(l,r)-4j>0\) by extracting
one \(D_0\), and the other changed terms contain the factor four.
This proves \eqref{calc:142f}, hence \eqref{eq:calculation-79}. All terms of \eqref{eq:calculation-79} are killed
on grade \(2j+1\) by the trace ideal and \(l>j\), so in particular
the quartic is ordinary at \(n\). The restriction to \(F^\times\)
is \(\Lambda'|_{F^\times}\) as required for the determinant.

The map is bijective onto \eqref{eq:calculation-79}. For a label change \(\delta\)
killing \(U_D^L\), \(R<L\le M\), write
\(\delta(1+z)=\psi_D(a z)\) on \(R\), with
\(v_Da\ge1-w-L\). This works since \(2R\ge M\).
Only \eqref{calc:142d}'s character changes in the correction, by the
character with values \(\psi_D(a z)\) at the endpoints.
We give the derivative character explicitly, including the
sign for the direction of the shift in \eqref{calc:141c}.
In fact take \(B_0=\Tr_{D/P}(a\bar\beta)\),
\(B_1=\Tr_{D/P}a\). The bounds
\(2v_P B_0\ge1-2j-L-s,\ 2v_P B_1\ge1-2j-L\)
follow from the relative trace ideal.
For \(h>j\) both summands of
\((B_0+c B_1)/N_c\) have grade at least
\(h+(1+k-2j)/4+(m-L)/2>h-j/2\) with \(k=|4h-s|\).
Put \(C_i=N_{P/F}B_i\) for \(i=0,1\), and
\(C_*=(C_0+C_1\beta^2)/P_\beta'(\beta)\), of grade at least
\(2+r-2L-w\). By \eqref{calc:130b},
\[
 \psi_D(a z)
 =\psi_F\!\left(\frac{c(C_0+c^2C_1)}{P_\beta(-c)}\right)
 =\psi_D\!\left(C_*T(\beta+c)\right).
\]
Indeed \(\Tr_{D/P}(a/(\beta+c))=(B_0+cB_1)/N_c\), so
\eqref{calc:130b} applies to this quotient. Put \(H=\max(s,4h)\).
The omitted mixed term is
\(c^2\Tr_{P/F}(B_0 B_1^\sigma)/P_\beta(-c)\), with \(\sigma\)
the involution of \(P/F\). Since \(\partial P_\beta(-c)=-4H\)
and the trace gains \(2j\), its grade is at least
\[
 -8h+2-4j-2L-s+2j+4H=1+2(m-L)+2k>0 .
\]
For the second equality use \(T(\beta+c)=\beta/(\beta+c)\).
The partial fractions of \(X(C_0+C_1X^2)/P_\beta(X)\)
at \(X=-c\) give
\[
 \Tr_{D/F}\left(\frac{\beta(C_0+C_1\beta^2)}
                 {(\beta+c)P'_\beta(\beta)}\right)
       =\frac{c(C_0+c^2C_1)}{P_\beta(-c)} .
\]
The logarithmic derivative product rule holds modulo grade \(w\)
by weighted division as before \eqref{calc:130h}. This suffices
because \(2+r-2L+w\ge1+l>0\). The derivative character kills
\(U_D^{L-1}\) by
\(1+r-L>0\), and is one at \(\beta\) since
\(\Tr_{D/F}C_*=0\). Thus for \(h\le j\) both sides are one
as the displacements have grade at least \(r\).
The transport of \eqref{calc:142b} carries the character to
the same cutoff on \(D_*\). Changes killing \(U_D^R\)
do not affect the correction at all.

Start at any ordinary label on \(M\) for \(\beta\). Its output
divides a desired label satisfying \eqref{eq:calculation-79} with quotient trivial
on \(U_{D_*}^M\). Pull that quotient back by the inverse basis
map and multiply the input by it. The new quotient is trivial
on \(U_{D_*}^{M-1}\), and iteration reaches equality by the
preceding estimate. The same descent of a quotient proves
uniqueness. In particular \eqref{calc:141c} now gives every signed scalar
comparison at the fixed pair of coefficients.

\proofstep{4}{The unramified quadratic test}\hypertarget{proofstep:4086042}{} 

Under unramified quadratic extension \(K/F\), use the same
\(d,D_0\) as in Proposition~\ref{calc:130} and conjugation-compatible choices
of \(\Delta\). Basis transport commutes with the norm
modulo the relative grade \(2r\), enough for the label. The derivative and index in \eqref{calc:142b} take the norm
to the trace at their required precision. For the \(L_3\)
term choose a ground presentation of the norm of each
lifted endpoint modulo ground scalars and \(U_{D_*}^{2j}\).
Form a signed list consisting of the two conjugate endpoints
and the inverse ground list. The product at \(\alpha\) is
in \(F^\times U_{D_*}^{2j}\). Its evaluation at \(\beta\)
satisfies the same condition by basis transport. The associated
\(z_i\)'s are conjugation-compatible. Both the product
of \(1+z_i\) with multiplicities and the power sums of the
\(z_i\)'s are invariant. The proof of \eqref{calc:142d} with \(g=0\)
therefore applies to this list, evaluating the trace of
the invariant error over \(F\). In detail the valuation bounds
in \eqref{calc:142e} hold over \(PK\), the pair sums \(V,U\) belong to
\(P\), and the final Newton identity holds over \(D\).
This proves the norm relation for \(L_3\), since the conjugate
pair contributes the norm of \(1+z\) to the label and the
trace of \(z+z^3\) to its additive phase. No descent of a
squared sign is used. The signs of the two unramified compact
lifts agree on the valuation-preserving basis map, and the
extra sign from Proposition~\ref{calcs:D2.9} disappears after norm pullback.
As in Proposition~\ref{calcs:D2.9}, the lifted scalar comparison proves the original
unramified quadratic inducing comparisons.

\proofstep{5}{A ground formula for the correction character}\hypertarget{proofstep:4087742}{} We express \eqref{eq:calculation-79} over the ground field.

In fact write \(E_*=e_{2,D_*/F}(\alpha)\). Then
\begin{equation}\label{calc:142g}
\fitmath{.86\linewidth}{\mathcal E_\alpha(g)
          =\psi_F\big(-2D_0 g_0-D_0(E_*+D_0^2)g_2\big).}
\end{equation}
To prove this use \eqref{calc:130b} with ground scalar \(g_2\) and
\(P\)-argument \(pD_0/d\). It lies in the stated domain
because \(v_P(pD_0/d)\ge(-s+l)/2-j\),
\(v_Fg_2\ge s/2+M/4\), and \(2l+M>2j\).
That norm identity uses only the square-root construction, valid
also at positive valuation. Hence the term with \(r_{g_2}\)
contributes \(-D_0 N_{P/F}(p)g_2\) in the ground character.
Write \(C=\Tr_{P/F}(p+D_0)\),
\(T=\Tr_{P/F} A\). Since
\(E_*=T+N_{P/F}(p+D_0)\),
\(3T-N_{P/F}p=4T-E_*+D_0 C-D_0^2 .\)
The omitted \(4D_0 T g_2\) has positive grade by
\(\partial T\ge-2s+2j,\ \partial4\ge4j\), and the term
\(D_0^2 C g_2\) has grade at least
\(M+r+l_*-2j>0\), where \(l_*=\operatorname{break}(D_*/P)>j\).
This proves \eqref{calc:142g}.
\end{proof}

\begin{proposition}[The shifted quadratic-block inverse on classes]\label{calcs:D2.24}
For odd \(s>10e\), \(5j<s<6j\), and \(l>j\), the shifted fixed-label construction descends to a bijection on the strict closest-pair classes and their scalar-twist orbits. It preserves the signed scalar and unramified quadratic factors. The remaining scalar construction above \(10e\) is the equal-increment family; ramified and primitive tests have separate conditions.
\end{proposition}
\begin{proof}
We descend the fixed-label comparison of
Proposition~\ref{calc:142a}. On the compact side use the strict closest-pair
family of Proposition~\ref{calcs:D2.20} with first break \(j\), allowing its quadratic
field to change in the adaptation. On the arithmetic side use
the block of Proposition~\ref{calcs:D2.19} with that first break. In particular for
odd \(s>10e\) this and \eqref{calc:137b} cover every strict closest-pair
family of Proposition~\ref{calcs:D2.20}.

\proofstep{1}{Weighted field stability}\hypertarget{proofstep:4089890}{} 

In this calculation only, \(p\) denotes the trace of the
compact coefficient, hence \(p+D_0\) in \eqref{calc:141b}'s notation.
The letter \(R\) also has a local meaning.

Consider two strict-pair presentations with the same odd \(s\).
In each let \(D/P/F\) have breaks \(l>j\) and \(j\), respectively,
and write
\begin{equation*}
\fitmath{.987\linewidth}{p=\Tr_{D/P}\alpha,\quad A=N_{D/P}\alpha,\quad
 T=\Tr_{P/F}A,\quad N=N_{P/F}A,\quad
 C=\Tr_{P/F}p,\quad B=\Tr_{P/F}(p\bar A),\quad
 R=N_{P/F}p,\quad Z=T^2-4N .}
\end{equation*}
Here \(v_D\alpha=-s\), and \(\partial=4v_F\) on all fields.
All differences below compare ground quantities. The intermediate
fields need not have been identified. We use the same symbols in
each presentation and \(\Delta\) for a difference. Write
\(L=\min(l_1,l_2)>j\).

Give the symbols \(p,C\) weight one, \(A,T,R\) weight two,
\(B\) weight three and \(N,Z\) weight four. For an expression of
weight \(i\), its excess is \(\partial x+is\), denoted \([x]\).
Assume the two monic quartics of \(\alpha\) agree to excess
\(W>3j\), so that
\begin{equation}\label{calc:143a}
\fitmath{.86\linewidth}{P_\alpha(X)=X^4-CX^3+(T+R)X^2-BX+N,\qquad
 [\Delta C],[\Delta(T+R)],[\Delta B],[\Delta N]\ge W.}
\end{equation}
This convention is unchanged on passing between \(\alpha\)
and the uniformizer \(\varpi_F^k\alpha^\epsilon\),
\(4k-\epsilon s=1\). Indeed scaling preserves the relative
weights, and inversion reverses the polynomial and divides by
its constant term, of excess zero. The coefficient precision
and the constant-term precision are both preserved.

The trace ideals give
\begin{equation*}
\fitmath{.987\linewidth}{[A]=[N]=0,\quad [T]\ge2j,\quad [p]\ge L,\quad [R]\ge2L,
 \qquad [C],[B]\ge L+2j,\quad [Z]=4j .}
\end{equation*}
The last equality uses \(Z=(A-\bar A)^2\) and the odd valuation
\(v_P A=-s\), so that a ground multiple of \(A\) is a uniformizer.
If the first breaks are not initially identified, \eqref{calc:143a} already
forces equality when \(W>3\min(j_1,j_2)\). At a smaller break
\(j_i<2e\), the trace has \([T_i]=2j_i\), since
\(\partial 2=4e>2j_i\) and \([A_i-\bar A_i]=2j_i\).
Then \([T_i+R_i]=2j_i\), which distinguishes it from every
larger first break.

\proofstep{2}{The relative trace and mixed traces}\hypertarget{proofstep:4092176}{} 

Put \(t=[\Delta T]\). First \(t\ge\min(W,2L)>2j\). We claim
\begin{equation}\label{calc:143b}
\fitmath{.86\linewidth}{t\ge\min(W,W+L-2j)>W-j .}
\end{equation}
We use the exact identity
\begin{equation}\label{calc:143c}
\fitmath{.86\linewidth}{RZ=CBT-B^2-C^2N .}
\end{equation}
Its right hand side has difference of excess at least
\(\min(W+L+2j,t+2L+4j)\). Also
\([\Delta Z]\ge\min(2t,t+2j+4e,W+8e).\)
Consequently
\begin{equation*}
\fitmath{.987\linewidth}{[\Delta R]\ge
 \min(W+L-2j,t+2L,2L+2t-4j,2L+t+4e-2j,2L+W+8e-4j).}
\end{equation*}
Every term except the first exceeds \(t\) if \(t<W\), since
\(L>j,\ t>2j,\ 4e\ge2j\). Comparing \(\Delta T\) with
\(\Delta(T+R)\) proves \eqref{calc:143b}. No stronger bound than \(W\)
on the trace itself is needed.

\proofstep{3}{Compatible representatives of the norm phase}\hypertarget{proofstep:4092979}{} 

In each field choose \(d\) as in \eqref{calc:130b} so that
\(\psi_P(dz)=\psi_F(N_{P/F}z)\qquad(v_Pz>-j/2).\)
These representatives may be chosen with the very same
\(U=\Tr_{P/F}d\) and \(V=\Tr_{P/F}(dA)\).
Indeed identify the test lattices by the coordinates \(z=x+yA\).
Each summand has \(\partial\)-grade above \(-j\), by parity.
The two norm values agree in the character since the variations
\((\Delta T)xy,(\Delta N)y^2\) have positive grade by
\(t,W>2j\). Choose a representative in the first field,
then use the perfect trace pairing in the second with the same
two coordinates of the functional. This proves compatibility.
In particular \(\partial d=-2j\), by triviality of the norm
phase in positive grade and its nontriviality on the residue
field. Thus \(\partial U\ge0,\ \partial V+2s\ge0\).

For \(D_0=-N_{P/F}d\), of grade \(-4j\), one has
\(D_0 Z=V^2-UVT+U^2N .\)
This follows by multiplying \(V-UA\) and \(V-U\bar A\).
The difference on the right has grade at least
\(-4s+\min(t,W)\), whence
\begin{equation}\label{calc:143d}
\fitmath{.86\linewidth}{\partial( D_{0,2}/D_{0,1}-1 )
  \ge \min(t,W,2t-4j,t+4e-2j,W+8e-4j)
  > 2(W-3j)\qquad (3j<W\le4j).}
\end{equation}
The strict inequality follows from \eqref{calc:143b} and \(4e\ge2j\).
For arbitrary representatives the variation obeys
\(v_P(d'-d)\ge-\lfloor j/2\rfloor\) by duality, so the relative
norm variation has quartic grade at least
\(\min(4\lceil j/2\rceil,2\lceil j/2\rceil+2j)\ge 2j\).
This suffices for the same strict conclusion when \(W<4j\)
or \(j\) is odd. For even \(j\) and \(W=4j\) use the compatible
choice just constructed.

\proofstep{4}{Stability at the required unit grades}\hypertarget{proofstep:4094665}{} 

Return to the data of \eqref{calc:141a} and the prescription \eqref{calc:142g}. Set
\begin{equation*}
\fitmath{.86\linewidth}{W_0=s-2j>3j,\qquad W_1=s+1-M=n+\lfloor3j/2\rfloor>4j .}
\end{equation*}
Two polynomials agreeing to excess \(W\ge W_0\) have the
same discrepancy \eqref{calc:142g} on corresponding units of grade
\begin{equation}\label{calc:143f}
\fitmath{.86\linewidth}{v\ge M,\qquad v+W\ge s .}
\end{equation}
Indeed for \(W\le4j\) the relative variation of \(D_0\) has
grade at least \(2(W-3j)\) by \eqref{calc:143d}, for arbitrary choices.
For \(W>4j\) take the bound \(2j\) using \eqref{calc:143d} at \(4j\).
Write \(d_0\) for this lower bound. The variation of the
exponent in \eqref{calc:142g} has the following lower bounds, from
the first term, the variation of \(E_*\), that of its multiplier
and the cube respectively:
\begin{equation*}
\fitmath{.987\linewidth}{v-4j+4e+d_0,\quad v-4j+W,\quad v-2j+d_0,\quad
                        v+2s-12j+d_0 .}
\end{equation*}
We use \(\partial E_*\ge -2s+2j\). The bounds are positive.
For \(W\le4j\) this follows from \(s+W>8j,\ 3s+W>18j\)
and \(4e\ge2j\). For \(W>4j\) use \(s>5j\).
This proves \eqref{calc:143f} with common coordinates in the powers of
\(\alpha\). Under the normalized uniformizer identification
those coordinates agree relatively modulo grade \(W\), by
the companion bound on multiplication matrices and inversion.
This is enough as \(v+W>2j\), where both discrepancies are one.
Explicitly, a polynomial of grade \(v\) applied in the two
power bases differs after intertwining the bases by an operator
of grade at least \(v+W\), by telescoping each monomial.

A normalized polynomial move of excess \(W>3j\) from any
strict-pair field of first break \(j\) preserves this property
and the first break. Indeed its new derivative has excess
\(>3j\) by \eqref{calc:116b}. The coefficient
\(6a^2+3p_3a+p_2\) at a normalized uniformizer \(a\)
has grade exactly \(2+2j\), since among the three products
of two conjugate differences just one has the minimum.
This persists under the move, by the distinct valuation
classes of the three terms and the polynomial precision.
Three equal increments would now all exceed \(j\), impossible.
The same unique-minimum argument gives the claimed first break
in the new field. This reasoning includes \(j=2e\).

\proofstep{5}{Achieving and recovering the prescribed discrepancy}\hypertarget{proofstep:4097013}{} 

Start with a compact presentation ordinary at \(M\) as in Proposition~\ref{calcs:D2.20}.
At any new strict-pair quartic of the same first break the
relative trace can be shifted back by \(-D_0\) keeping the norm.
This again gives a quadratic field of relative break \(>j\)
as in \eqref{calc:141b}. Thus \eqref{calc:142g} defines a target on each such presentation.
For a fixed compact polynomial it is independent of the
representative of \(d\). In the preceding four bounds take
\(W\) arbitrarily large and \(d_0=2j\). The remaining lower
bounds are \(v+4e-2j,\ v,\ v+2s-10j\), all positive. Its restriction to \(U^{2j+1}\) is one.

At first the discrepancy and the target agree on
grade \(2j+1=s+1-W_0\). Suppose they agree on grade
\(s+1-W\) with \(W_0\le W<W_1\). On grade \(M\) their
quotient is additive. For the discrepancy use
\(2M>2j,\ 2M>s-w\), the already known ordinary law at
\(2j+1\), and the multiplicativity of the label. For the
target use \eqref{calc:142g}. The last-column pairing of \eqref{calc:116d}--\eqref{calc:116e}
therefore gives a change of excess at least \(W\) making the
discrepancy agree with the old target on all of grade
\(M\). Indeed the annihilator at grade \(s+1-W\) starts at
\(W+4\) in the last column, and the errors have grades at least
\(-s+2W+M,\ -s+W+2M,\ -s+2W\), all positive.
The field still has the required form by the preceding paragraph.
By \eqref{calc:143f} the new target agrees with the old one on grade
\(s-W\). This improves the precision by one and gives \eqref{eq:calculation-79}
after finitely many steps.

Conversely a prescribed presentation can be made ordinary
at \(M\) in one such move starting at \(W_0\), using target
one. This puts it in the asserted compact family. For two
isomorphic prescribed presentations the first breaks therefore
agree by Proposition~\ref{calcs:D2.20}. The common-chain precision \(n+4\) improves
first to \(W_0+4\) by the ordinary law at \(2j+1\) in both
presentations, using \eqref{calc:116d}--\eqref{calc:116e} as in Proposition~\ref{calcs:D2.20}. At excess
\(W\ge W_0\) the two discrepancies agree on grade \(s-W\)
by \eqref{calc:143f} as long as \(W<W_1\). The pairing improves the
excess to \(W+1\). We obtain weight \(W_1+4\), as required.

\proofstep{6}{Identifying compact and arithmetic classes}\hypertarget{proofstep:4099144}{} 

Now \(W_1>4j\). The closest-pair comparison of \eqref{calc:140h} identifies
\(P\) and gives relative polynomial excess
\(W_1-2j=m+\lfloor j/2\rfloor\). Removing \(D_0\) from the trace
preserves this excess, since after identification one may use
a common representative, and even a change contributes only
at excess at least \(r+2j>W_1-2j\). Conversely the relative
agreement of \eqref{calc:140c} gives the same absolute agreement after
adding \(D_0\), by the two distant factors.

Given two isomorphic prescribed compact presentations, transport
the first corrected relative type to the second relative
coefficient using this precision. Its ordinary law at \(M\)
persists by the pairing of \eqref{calc:140c}. The resulting compact output
at the second coefficient has the same centre and scalar tests
as the second presentation. Compact separation identifies those
labels, then Proposition~\ref{calc:142a} identifies the relative labels.
Conversely the field and relative block are intrinsic up to
conjugacy by Proposition~\ref{calcs:D2.19}. Between two adapted presentations for one
relative type the polynomial comparison just made permits
ordinary quartic transport. The centres and signed scalar tests
coincide, giving the same compact class by separation.
This proves the inverse assertions and independence of choices.

\proofstep{7}{Lower scalar translates in the shifted comparison}\hypertarget{proofstep:4100507}{} 

We use \eqref{calc:141a}--\eqref{calc:141b}, and take a scalar of positive height \(h<s/4\)
with ground coefficient \(q\). For its restriction by norm
use \(q'=q+\Delta\) from \eqref{calc:130b}, also when
\(h\le j\). Then
\begin{equation}\label{calc:143g}
\fitmath{.86\linewidth}{b=s-2h-2j\ge R,\qquad l+b>3j/2,\qquad
            m>3j/2,\quad n\le3j .}
\end{equation}
Indeed \(4h\le s-1\) gives \(b\ge R=(s+1)/2-2j\),
and \(s>5j\) gives \(R>j/2\).
Put \(H=\max(h,2h-j)\). Then \(m>H\).
For \(v_P y>H/2\) both \(N_{P/F}y\) and \(\Tr_{P/F}y\)
have ground order \(>h/2\), the latter by the trace bound
\(\lceil(v_Py+j)/2\rceil\). Also \(v_P y>h-j/2\).
Thus for the scalar character \(\chi\),
\[
 \chi_P(1+y)=\psi_F(q\Tr_{P/F}y+qN_{P/F}y)
            =\psi_P(q'y),\qquad v_Pq'\ge-H-j .
\]
Only this bound is needed, even if the pullback drops in
height. For a relative matrix increment of chain grade \(m\)
the trace has \(P\)-order at least \(\lceil m/2\rceil\) and
the determinant at least \(m\). The latter term multiplied by
\(q'\) has order at least \(1-j\), the conductor exponent
of the trace additive character. This gives the ordinary law
at \(\beta+q'\) in grade \(m\). Its field and break are
unchanged as \(q'\in P\) and \(2(H+j)<s\).
For the quartic translate the corresponding trace and higher
minor bounds in grade \(n\) are \(\lceil n/4\rceil>h/2\)
and \(\lceil n/2\rceil>h\), so \(\alpha+q\) is ordinary there.

If needed, adapt the relative label on grade
\(M=m-\lfloor j/2\rfloor\) by the companion argument of
\eqref{calc:140c}. Indeed \(2M\ge m\) and \(2M>s-2j-l\).
Starting at an ordinary presentation gives polynomial weight
\(m+2\) for this change, which preserves the strict inequality
of the relative break with \(j\).

We apply the trace shift \(+D_0\) to the new relative polynomial.
Before the companion adaptation, the shifted trace and norm at
\(\beta+q'\), compared to those of \(\alpha+q\), differ by
\(2\Delta,\qquad (p+2q)\Delta+\Delta^2-D_0q .\)
Their excess grades with \(X\) of weight \(-s\) are at least
\(4e+b\) and \(\min(l+b,2b+2j)\), respectively.
Indeed \(\partial\Delta\ge -s+b\) and
\(\partial(\Delta^2-D_0q)\ge-4h-2j\) by \eqref{calc:130b}.
Also \(\partial(2q)=4e-4h\ge-s+l\), since
\(l\le4e\) by the quadratic different bound over \(P\).
As \(j\le2e\) and \(b\ge n-2j\), we have \(4e+b\ge m\).
The adaptation adds polynomial errors of excess at least \(m\)
even after shifting the trace, since the same \(D_0\) is added.
The excess convention is unchanged under normalization
\(a=\varpi_F^k X^\epsilon,\ 4k-\epsilon s=1\). Indeed scaling
preserves it, and inversion replaces the trace and norm by
the trace divided by the norm and the reciprocal norm, with
the normalized norm a unit. Thus the final normalized relative
polynomial agrees with that at \(\alpha+q\) to weight \(2+d\),
where
\(d=\min(m,l+b,2b+2j)>3j/2\ge n/2 .\)
The conjugate relative polynomial evaluates there to grade
at least \(2+\min(d,2j)\), by \eqref{calc:133b}. Multiplying, the quartic
evaluation has grade at least
\begin{equation}\label{calc:143h}
\fitmath{.86\linewidth}{4+d+\min(d,2j)\ge4+n .}
\end{equation}
This ordinary quartic precision suffices for the last-column
transport after \eqref{calc:133b}. At the common coefficient
the two labels have the same centre and scalar factors:
applying a further scalar \(\xi\) uses exactly the already
compared test \(\chi\xi\) on the original pair. Thus
Lemma~\ref{lem:two-scalar-integrals} gives equality of the
labels on the coefficient and all its scalar shifts. The two
odd progressions and \eqref{calc:107q} give equality on the
whole field. This uses no ramified quadratic comparison.
A tame or unramified twist uses \(q=q'=0\) directly.

\proofstep{8}{Combining the strict closest-pair ranges}\hypertarget{proofstep:4103069}{} 

If \(s>6j\), the compact grade of Proposition~\ref{calcs:D2.20} is at least as
strong a condition as enhancement at \(m=n-j\). Conversely
an enhanced presentation with \(l>j\) can be made ordinary
at \(M=m-\lfloor j/2\rfloor\) by a last-column change of
excess at least \(n+j\). Indeed \(2M\ge m,\ 2M>s-w\)
and the errors of \eqref{calc:116d} are then positive. Since \(n+j>4j\),
this preserves the closest pair and its field. Thus the
compact family of \eqref{calc:137b} is exactly the corresponding part
of the intrinsic classification of Proposition~\ref{calcs:D2.20}. On the Weil side
Proposition~\ref{calcs:D2.19} recovers the block field uniquely among inducing fields
of least break. This rules out intersections between the two
ranges on either side. Consequently, for all odd \(s>10e\)
only the equal-increment family can still require
a scalar and unramified construction. The ramified and
primitive tests have separate hypotheses.
\end{proof}

\subsection{Equal increments and the fourth norm}

\begin{proposition}[The direct equal-increment scalar construction]\label{calcs:D2.25}
Suppose the quartic has equal conjugate increments \(u<2e\) and odd wild different \(3u\). The direct equal-increment construction gives the scalar and unramified quadratic comparison for odd \(s\ge15\) with \(5u<s\), including \(s>6u+1\). The ramified quadratic comparison is a separate calculation.
\end{proposition}
\begin{proof}
We use \eqref{calc:144a}--\eqref{calc:146a}
for the equal-increment scalar comparison throughout the direct
range $s\ge15$, $5u<s$, including $s>6u+1$.
Keep the hypotheses $u<2e$ and $w=3u$ odd of
Proposition~\ref{calcs:D2.26}. We use the local endpoints, the Gaussian
relation theorem and its unramified norm identity.

For the initial compact adaptation when $s<10e$, use the
polynomial argument of \eqref{calc:238b}--\eqref{calc:238c}.
If $8e<s<10e$, its two adaptations require only $n=(s+1)/2>4e$.
If $s<8e$, put $L=\lfloor s/5\rfloor+1$ and $a_*=n-L$.
Then
\[
 2L>2s/5>(s+3)/4\ge\lceil n/2\rceil,\qquad
 n+\lfloor n/2\rfloor>2a_*.
\]
These inequalities make both trace errors positive in that argument,
with each shift capped by half the current wild different;
the second cap uses the different after the first move.
They give the adapted equal-increment presentation ordinary at
$J=n-\lfloor3u/2\rfloor$ and its intrinsic recovery, since
$2(n+\lfloor3u/2\rfloor)\ge s+3u>8u$.
Only this algebraic presentation argument is used here, before
any scalar comparison. It supplies the initial presentation in
\eqref{calc:146e} throughout the enlarged range.

The derivative estimate in \eqref{calc:144a} uses $4e>2u$. For \(B\ge s\), the estimates at \eqref{calc:144e}--\eqref{calc:144l} use \(B>5u\). For instance \(L\ge(B-4u)/2\) gives \(2L+2u\ge B-2u>B/2\), \(4L+3u\ge 2B-5u>B\), \(2L+L'+3u\ge (3B-5u)/2>B\). The polar remainder for the cubic is therefore trivial. The one-field argument after \eqref{calc:109i} gives
multiplicativity of the formal Gaussian prescription even when
\(m-w\le0\). The actual support is determined at the original
grades in the calculation of \eqref{calc:144e}--\eqref{calc:144g}.

The one change in passing to the genuine compact presentation in \eqref{calc:144a} is the assertion \(m\ge k_0=s-3u\), which fails for \(s>6u+1\). In every range \(m>2u\), \(m\ge J=(s-3u)/2+1\), and \(m-1>2u\) on the direct scale. The bound \(k-2u\) on the two unit lines and \eqref{calc:107q} give \(r_0|_{U_D^m}=1\). The supplementary character kills this group by \eqref{calc:144j}--\eqref{calc:144l}, since its elements have grade \(>2u\). The arithmetic character is ordinary there. After multiplication by the coefficient the trace change has grade at least
\(-s+m+\min(2s-8u,3s-12u)>-s+m+k_0=m-3u .\)
For \(s>6u+1\) this is positive, and for \(m=k_0\) use \(-s+2m=1\). For \(m>k_0\) both ordinary phases are trivial. This verifies the compact law before using the inverse. The norm comparison \eqref{calc:144m}--\eqref{calc:144n} uses \(2L_s\ge J,\ 4L_s+3u>s\) and the same bounds on the polar terms.

For the inverse, \eqref{calc:145b}--\eqref{calc:145g} use
\(H=J-1>u,\ s+J>6u,\ 4e>2u\). For \(J>2u\)
the discrepancy in \eqref{calc:145a} is trivial. In \eqref{calc:145l}
the first phase gains \(H-u>0\). For the second, \(k\ge R-1\)
gives
\(b_{\rm low}(1)+k\ge3(s-4u-1)/4>0\)
and \(b_{\rm low}(k)+1\ge3(H-u+1)/4>0\),
also for \(u\le1\). In \eqref{calc:146e}, \(2i_0\ge2J\ge n\)
for \(s>6u+1\). The final gain in \eqref{calc:146d} is
\(2(s-4u)+2u-W_1=3(s-5u)/2>0\).
Thus the same companion pairing and finite improvement apply.

For line recovery in \eqref{calc:140e} use \(W_F^{s/5}\), since
\(u<s/5<(s-u)/4\). For lower twists use
\eqref{calc:146f}--\eqref{calc:146g} directly. With \(A=s/2-2u\),
the mixed terms have excess at least
\(\min(3A+u,A+3u)>s/2\). The pure norm cancels the linear
shift and the doubled terms have excess at least
\(4e+2s-8u>s/2\). This gives ordinary transport at \(n\)
and scalar equivariance by separation.
\end{proof}

\begin{proposition}[The fourth norm at the equal-increment midpoint]\label{calcs:D2.26}
Let the three quartic conjugate increments equal \(u<2e\), with odd \(w=3u\), and suppose \(s>10e\) is odd with \(5u<s\le6u+1\). Retaining the fourth norm term at the midpoint gives the displaced scalar construction and its unramified quadratic compatibility, including scalar translates.
\end{proposition}
\begin{proof}
Suppose all three conjugate increments of the totally ramified quartic \(D/F\) equal \(u\), where \(w=3u\) is odd and \(u<2e\). Let \(s\) be odd with
\begin{equation}\label{calc:144a}
\fitmath{.86\linewidth}{5u<s\le6u+1,\quad s>10e,\qquad v_D\beta=-s,\qquad
                 P(X)=N_D(X-\beta).}
\end{equation}
Here oddness of \(w\) is automatic. For a normalized uniformizer the second coefficient has excess at least \(2u\) by the sum of products of two conjugate differences in the translated polynomial, since the trace has gain \(3u\) and \(4e>2u\). Thus in the derivative the terms from the even powers have excess at least \(\min(8e,4e+2u)>3u\). One of the odd powers realizes the different, with odd excess since their grades are distinct modulo four. Also \(6u\ge s-1\ge10e\), so \(u\ge5/3\).

Throughout \(\partial=4v_F\) on extensions. Take a genuine arithmetic character \(\theta\) of Swan \(s-w\), ordinary at \(\beta\) on \(J_s=\lfloor(s-w)/2\rfloor+1\). The calculation gives its complete scalar comparison at a displaced quartic polynomial. All raw \(D\)-phases of grade \(>-w\) vanish. Inequalities using nonintegral grades mean the corresponding inequalities on intrinsic integer valuations.

\proofstep{1}{Two universal dual coefficients}\hypertarget{proofstep:4109782}{} 

Write \(E(x)=e_{2,D/F}(x)\), \(N(x)=N_Dx\). The trace has gain \(3u\), \(E\) has gain \(2u\), and the polar of \(E\) has gain \(3u\). For \(E\) one may expand each conjugate around \(x\), using the increment bound, the trace and \(\partial(2)\ge2u\). The third minor has gain \(3u\) by Newton's identity. On \(v_Dx>-3u/2\) the phase \(\psi_F(E(x))\) is additive, and on \(v_D x>-u/2\) the phase \(\psi_F(N(x))\) is additive. For the latter assertion expand \(N(x+y)\) by \(N(x)N(1+y/x)\), whose mixed terms have the respective gains \(3u,2u,3u\). Choose \(D_2,D_4\in D\) by trace duality so that
\begin{equation}\label{calc:144b}
\fitmath{.86\linewidth}{\begin{array}{ll}
 \psi_D(D_2x)=\psi_F(E(x)) &(v_Dx>-3u/2),\\
 \psi_D(D_4x)=\psi_F(N(x)) &(v_Dx>-u/2).
 \end{array}
 \qquad
 \partial D_2\ge-2u,\quad \partial D_4\ge-3u .}
\end{equation}
The bounds follow from triviality on grades \(>-u\) and \(>0\). Put \(C_i=N(D_i)\), allowing \(C_2=0\).

Choose \(a=\kappa\beta^\epsilon\) of grade one, \(\pi=-N(a)\). Its polynomial \(X^4+p_3X^3+p_2X^2+p_1X-\pi\) has respective excesses at least \(3u,2u,3u\), so \(a^4/\pi\in U_D^{\lceil2u\rceil}\). For \(t=\sum_{i\ge-h}[t_i]\pi^i\in F^\times\) choose
\begin{equation}\label{calc:144c}
\fitmath{.86\linewidth}{b_t=\sum_i [t_i^{1/4}]a^i,\qquad r_t=b_t^2,\qquad
   \partial b_t=-h,\qquad b_t^4/t\equiv N(b_t)/t\equiv1
                                         \pmod{\partial\ge2u}.}
\end{equation}
Indeed all mixed fourth-power terms gain \(\partial(2)\), and \(N(x)/x^4\equiv1\) at that precision by expansion in conjugate increments, whose sum has grade at least \(3u\). At \(t=0\) use both roots zero. We need the stronger square scaling
\begin{equation}\label{calc:144d}
\fitmath{.86\linewidth}{\partial\big(E(rx)-tE(x)\big)\ge 2\partial x+\partial t+4u
 \quad\text{if }r^2/t\equiv1\pmod{\partial\ge2u}.}
\end{equation}
First prove \(\partial(E(a^2x)-\pi E(x))\ge2\partial x+4+4u\). Its polar has the asserted gain, since products of two traces gain \(6u\) and \(\Tr((a^4-\pi)xy)\) gains \(5u\) relative to \(4+\partial x+\partial y\). For \(x=1\) use \(E(a^2)=p_2^2-2p_1p_3-2\pi\), \(E(1)=6\). For \(x=a\) use \(a^3\equiv\pi/a\) relatively to grade \(2u\), \(E(\pi/a)=-\pi p_2\), and \(\partial(2)\ge2u\). Such relative replacements gain at least \(4u\) in \(E\) by its polar and pure bounds. For \(x=a^2,a^3\) replace \(a^4\) by \(\pi\) in the first argument and use the first two cases. This proves the assertion by the valuation basis.

Take the even and odd Teichm\"uller parts \(A+B a^2\) as in \eqref{calc:122g}, so \(A^2+\pi B^2\equiv t\) relatively through grade \(2u\). The mixed term is harmless since
\(\Tr((ax)^2)=(\Tr(ax))^2-2E(ax)\)
has gain at least \(4u\). Thus \eqref{calc:144d} holds for this root. Any other indicated \(r\) differs from it relatively by grade at least \(u\), and the polar and pure gains again give \eqref{calc:144d}.

\proofstep{2}{Actual support and the new stationary centre}\hypertarget{proofstep:4112769}{} 

For \(t\) as above put \(N_0=\max(s,4h)\), also \(N_0=s\) at zero. To lighten formulas in estimates write \(B=N_0\), and use \(N(x)\) exclusively for the quartic norm. Put
\begin{equation*}
\fitmath{.987\linewidth}{J=\lfloor(B-3u)/2\rfloor+1,\quad L'=\lceil(B-3u)/2\rceil,
 \quad I=\lfloor(B-2u)/2\rfloor+1,\quad L=\lceil(B-4u)/2\rceil .}
\end{equation*}
Then \(I+L=B+1-3u,\ J+L'=B+1-3u\). We have \(2L\ge J,\ 4L+3u>B,\ 2L+L'+3u>B\), by \(B>5u\). The same inequalities hold with \(B=s\), so as in \eqref{calc:122c} the true character on its corresponding residual group is
\begin{equation*}
\fitmath{.987\linewidth}{\psi_D(\beta x)/\theta(1+x)=Q(x)\psi_D(-\beta x^3/3),\qquad
 Q(x)=\psi_D(\beta x^2/2-u_Dx),\qquad Q|_{J_s}=1.}
\end{equation*}
Let \(\chi\) be the scalar test at \(t\), \(h>0\), and \(\Psi_t\) the purely quadratic integrand of \eqref{calc:122d}. On grade \(L\) its expression is \(Q(x)\psi_F(-tE(x))\), by the ordinary law on the scalar trace. The full residual integrand is
\begin{equation}\label{calc:144e}
\fitmath{.86\linewidth}{\Psi_t(x)\,\psi_D(-(\beta+t)x^3/3)\,
                                    \chi(1+N(x))^{-1}.}
\end{equation}
Indeed the ordinary coefficient is \(\beta+t\) on \(I\), by \(I+3u>B/2,\ 2I+2u>B,\ 3I+3u>B,\ 4I>B\). On \(L\), the trace, second and third minors have grades at least \(L+3u,2L+2u,3L+3u\), all \(>B/2\). Their products with the fourth have grades \(>B\), using \(6L+2u>B\) and \(5L+3u>B\). Newton's third identity costs only errors of grade at least \(3L+5u>B\). This proves \eqref{calc:144e}, retaining the full scalar at \(1+N(x)\). Both the Tate integral and its purely quadratic reference have the same ordinary localization and normalization, as in \eqref{calc:122d}.

Write \(z=\beta+t\) and set
\begin{equation}\label{calc:144f}
\fitmath{.86\linewidth}{a_t=D_2r_t/z,\quad b'_t=D_4 b_t/z,\quad x_t=a_t+b'_t,\qquad
  \partial a_t\ge B/2-2u,\quad \partial b'_t\ge3B/4-3u .}
\end{equation}
On grade \(J\), \(\Psi_t(y)=\psi_D(-D_2r_t y)\), by \eqref{calc:144b} and \eqref{calc:144d}. On the larger grade-\(L'\) ideal the scalar norm phase is \(\psi_D(D_4 b_t y)\): indeed \(v_D b_t y\ge L'-h>-u/2\), \(4L'>B/2\) and \(4L'+2u>B\). Its mixed increments against any \(x\) of grade \(L\) are killed, by
\begin{equation*}
\fitmath{.987\linewidth}{3L+L'+3u>B,\quad 2L+2L'+2u>B,\quad L+3L'+3u>B .}
\end{equation*}
Also \(4L+4L'>B\), so the multiplicative denominator contributes nothing. The cubic is constant on each \(L'\)-coset inside \(L\). In fact for \(x\in\pp_D^L,\ y\in\pp_D^J\), translation by
\(y\) multiplies the full integrand by
\[
 \psi_D\bigl((zx-D_2r_t-D_4 b_t)y\bigr).
\]
The polar of the second minor contributes \(\psi_D(txy)\)
because the product of the two traces has, after multiplication
by \(t\), grade at least \(L+J+6u-B>0\).
The purely quadratic reference omits \(D_4 b_t\).
As \(v_Dz=-B\) and \(J+L'=B+1-3u\), orthogonality selects
\(x_t+\pp_D^{L'}\) and \(a_t+\pp_D^{L'}\), respectively.
Both centres lie in \(\pp_D^L\) by \eqref{calc:144f}, since
\(3B/4-3u\ge B/2-2u\). Translate the latter coset by \(b'_t\). Its varying polar term \(\psi_D(D_4b_t y)\) exactly cancels the varying norm term for every \(y\) of grade \(L'\). Thus the ratio of the full integral to the reference is
\begin{equation}\label{calc:144g}
\fitmath{.86\linewidth}{Q(b'_t)\,\psi_D(D_2r_t b'_t-z x_t^3/3)
       \,\psi_F(-t E(b'_t))\,\chi(1+N(x_t))^{-1}.}
\end{equation}
\proofstep{3}{Polynomial displacement and cancellation of the mixed cubic}\hypertarget{proofstep:4115855}{} 

We use the compact polynomial
\begin{equation}\label{calc:144h}
\fitmath{.86\linewidth}{P_*(X)=P(X)+C_2 X^2-C_4 X .}
\end{equation}
The value at \(X=-t\) is \(P(-t)(1+H_t)\) with
\(H_t=(C_2t^2+C_4t)/P(-t)\). The two added terms have relative weights at least \(2s-8u>2u,\ 3s-12u>3u\), where \(X\) has weight \(-s\). In particular \(v_F H_t>0\).

The first and third mixed terms of \(N(x_t)\) are killed under \(\chi\), since with \(a_0=B/2-2u,\ b_0=3B/4-3u\) we have \(3a_0+b_0+3u>B,\ a_0+3b_0+3u>B\). The two pure terms agree with \(H_t\) beyond grade \(B\) by \eqref{calc:144c}, whose norm precision doubles for \(r_t\). Indeed \(4a_0+4u>B,\ 4b_0+2u>B\). The second mixed term
\(M_t=N(a_t)E(b'_t/a_t)\)
has grade at least \(2a_0+2b_0+2u>B/2\), and multiplying by \(H_t\) gives grade \(>B\) since \(6a_0+2b_0+2u>B\). We use \(M_t=0\) if \(D_2=0\). Hence
\(\chi(1+N(x_t))=\chi(1+H_t)\psi_F(t M_t)\).

Put \(Y=D_2D_4 b_t^5/z^2\). Then
\(t M_t\equiv E(Y)\pmod{\pp_F}.\)
For \(D_2\ne0\), apply \eqref{calc:144d} to \(x=D_4/(D_2 b_t)\), \(r=D_2^2 b_t^6/z^2\), with scalar \(tN(a_t)\). The square ratio is one to relative grade \(2u\) by \eqref{calc:144c} and \(N(z)/z^4\equiv1\) at that precision. The error bound is at least \(2\partial Y+4u\ge3B/2-6u>0\). Moreover \(\partial Y\ge3B/4-5u>-3u/2\), so
\(\psi_F(t M_t)=\psi_D(D_2Y)=\psi_D(z a_t^2 b'_t).\)
This value is a sign since \(\partial(2E(Y))\ge2\partial Y+4u>0\). Indeed the norm in \eqref{calc:144g} contributes
\(\psi_F(-t M_t)\), and the cubic contributes
\(\psi_D(-z a_t^2 b'_t)\). These are the same sign, so their
product is one. When \(D_2=0\) both arguments vanish. The cubic terms with two or three \(b'_t\)'s are killed by \(a_0+2b_0+3u>B\). Therefore \eqref{calc:144g} is precisely \(\chi(1+H_t)^{-1}\) times
\begin{equation}\label{calc:144i}
\fitmath{.86\linewidth}{\mathcal R(t)=Q(b'_t)\,\psi_D(D_2r_t b'_t-z a_t^3/3)
                               \,\psi_F(-t E(b'_t)).}
\end{equation}
For integral nonzero \(t\), define \eqref{calc:144i} directly; every displayed factor is one by the valuation bounds using \(h\le0\). At zero the same is true. The ratio of the arithmetic and displaced compact endpoint norm evaluations is thus absorbed by \eqref{calc:144h}, including when the full scalar term was outside the ordinary group.

\proofstep{4}{Exact relations for the remaining phases}\hypertarget{proofstep:4118087}{} 

We show that the prescriptions \eqref{calc:144i} at \(\beta+t\), with trivial ground restriction, kill \(U_D^{\lceil2u\rceil}\). Powers and pair sums below are signed as in \eqref{calc:136a}, including the self coefficient \(\binom{m_i}{2}\). Suppose
\begin{equation*}
\fitmath{.987\linewidth}{f(X)=b\prod_i(X+t_i)^{m_i},\qquad f(\beta)\in U_D^{\lceil2u\rceil},
 \qquad T_i=\frac{\beta}{\beta+t_i}.}
\end{equation*}
Put \(p_j=\sum m_iT_i^j\), and use \(e_j(T)\) for the degree-\(j\) coefficient of \(\prod(1+T_iU)^{m_i}\). Then
\begin{equation}\label{calc:144j}
\fitmath{.86\linewidth}{e_1(T),e_2(T),e_3(T)\equiv0\pmod{\partial\ge2u}.}
\end{equation}
Indeed write \(f=B/C\) in finite products and divide \(B-C\) by \(P\) in weights \(\partial X=-s\). As in \eqref{calc:136a} the valuation basis bounds the remainder at the common weight plus \(2u\), and the coefficients of degrees one through three in \(P(\beta(1+U))\) have weights at least \(-4s+2u\). For the second use the conjugate increments and for the third use the trace and \(\partial(4)\). Therefore the first three coefficients in \(f(\beta(1+U))/f(\beta)\) vanish at the indicated precision. No vanishing is claimed for higher coefficients. In particular \(p_1,p_2,p_3,p_4,p_6\) vanish by Newton's formula and squaring modulo two.

Write \(b_i=b_{t_i}\), \(z_i=\beta+t_i\), and put
\begin{equation*}
\fitmath{.987\linewidth}{U_i=b_i/z_i,\qquad V_i=b_i^3/z_i,\qquad
           B_i=D_4 U_i,\quad Y_i=D_4 V_i=r_{t_i}B_i .}
\end{equation*}
Here \(B_i=b'_{t_i}\) from \eqref{calc:144f}. By \eqref{calc:144c},
\begin{equation*}
\fitmath{.987\linewidth}{\beta^3 U_i^4\equiv T_i^3(1-T_i),\qquad
   \beta V_i^4\equiv T_i(1-T_i)^3
                         \pmod{\partial\ge2u}.}
\end{equation*}
All mixed terms of the fourth powers of their sums vanish at this precision after the indicated scaling. It follows that
\begin{equation}\label{calc:144k}
\fitmath{.86\linewidth}{\begin{aligned}
 \partial\sum m_i B_i&\ge 3s/4+u/2-3u>(s-3u)/2,\\
 \partial\sum m_i Y_i&\ge s/4+u/2-3u>-3u/2 .
 \end{aligned}}
\end{equation}
The two polar terms must be taken together. Modulo grade \(2u\) the fourth power
\begin{equation*}
\fitmath{.987\linewidth}{\beta^2\big(\beta e_2(U)+e_2(V)\big)^4}
\end{equation*}
equals \(e_2(T^3+T^4)+e_2(T+T^2+T^3+T^4)\). This vanishes: the two summands add to
\(e_2(T+T^2)+p_4+p_6+(p_3+p_4)(p_1+p_2)\)
modulo two, and \(e_2(T+T^2)=(1+e_1)e_2+e_2^2+e_3\). The identities apply to signed multiplicities by reducing each exponent modulo four in the formal products through degree three. Consequently
\begin{equation}\label{calc:144l}
\fitmath{.86\linewidth}{\partial\big(\beta e_2(B)+e_2(Y)\big)+w
         \ge (s+u)/2-6u+3u>0 .}
\end{equation}
Now the product of the \(Q(B_i)\)'s is \(\psi_D(-\beta e_2(B))\) by the first line of \eqref{calc:144k} and the polar of \(Q\). The terms \(t_iE(B_i)\) can be replaced by \(E(Y_i)\) by \eqref{calc:144d}, since \(2\partial Y_i+4u\ge s/2-2u>0\). By the second line of \eqref{calc:144k}, \(\psi_D(D_2\sum m_iY_i)=\psi_F(E(\sum m_iY_i))\). Subtract the individual second minors. Their polar \(\Tr x\Tr y-\Tr(xy)\) contributes just \(-\Tr e_2(Y)\) to the phase, since the products of traces have grade at least \(s/2>0\). Hence the first three factors, excluding the cubic in \eqref{calc:144i}, have product one by \eqref{calc:144l}.

Finally \(z_i a_{t_i}^3=D_2^3 b_i^6/z_i^2\). The expression \(\beta(\sum m_i b_i^6/z_i^2)^2\) is congruent to \(\sum m_i T_i(1-T_i)^3\) modulo grade \(2u\). The mixed terms have a factor two, and the remaining error is bounded by \eqref{calc:144c}. The last sum is zero to that precision by \eqref{calc:144j}. Thus the total cubic argument has grade at least \(-6u+s/2+u>-3u\). This proves all the asserted relations for \eqref{calc:144i}.

\proofstep{5}{Realizing the compact presentation}\hypertarget{proofstep:4121981}{} 

Let \(k_0=s-3u\), an even integer, \(k_0>2u\). The purely formal Gaussian prescription of \eqref{calc:107c} is a character \(r_0\) by the formal-offset argument following \eqref{calc:114c}. Its source quadratic character is one on \(J_s\) and hence on the original midpoint. The same proof of \eqref{calc:118c} works with the present \(L_s,I_s\): on the corresponding grade \(L\), the scalar trace is ordinary and its trace-square phase gives exactly \(\psi_F(-t E(x))\). The Fourier translation on the upper side stays in the residual group since \(L_s+4h-s\ge L_{4h}\). In either line of \eqref{calc:118c}, an odd increment of grade \(k\), or a change of that grade, has exponent bounded below by
\(-s+k+2L_s+2u\ge k-2u .\)
Thus \(r_0\) kills \(U_D^{k_0+1}\) by \eqref{calc:107p}--\eqref{calc:107q}: for the grades \(k\equiv2\bmod4,\ k>k_0\) the adjacent grade \(k-1\) still exceeds \(2u\). The ground character \(\Delta_D\) is unramified.
Indeed in a normal closure let \(\pi_1,\ldots,\pi_4\) be the
conjugates of a uniformizer of \(D\). All their pairwise
differences have the same valuation. In that graded piece
the four classes of \(\pi_i-\pi_1\) are distinct. Wild inertia
fixes the graded piece and therefore permutes the four points
by translations, with displacement the class of
\(\sigma\pi_1-\pi_1\). Every nonidentity translation consists
of two transpositions, so its sign is positive. The remaining
inertia quotient has odd order. Put \(M=r_0\mathcal R\), where \(\mathcal R\) is \eqref{calc:144i}. This is a character trivial on \(U_D^{k_0+1}\), by \eqref{calc:144j}--\eqref{calc:144l} and generation, with \(M|_{F^\times}=\Delta_D\).

Each root \(\gamma\) of \eqref{calc:144h} has grade \(-s\) by its Newton polygon, so \(D_*=F[\gamma]\) is totally ramified quartic. Its three conjugate increments remain \(u\). Indeed the normalized polynomial \(P_*(\gamma(1+U))/\gamma^4\) has first coefficient of grade exactly \(3u\), second of grade at least \(2u\), and third of grade at least \(u\). For the first, the original derivative terms at weight \(-s\) have distinct residues of their grades modulo four and minimum \(3u\) after normalization. The new linear coefficient has greater excess and the derivative of the new quadratic term gains \(\partial(2)\). For the other two use \eqref{calc:144h}, the original second coefficient bound and the trace. This proves the claim by the Newton polygon after removal of the zero root.

Power-basis substitution \(\beta\mapsto\gamma\) identifies the multiplicative groups modulo units of grade \(k_0+1\), preserving valuations and ground scalars. In fact every polynomial product reduces modulo the monic polynomial without decreasing its weight. The two reductions agree at every relative grade below \(\min(2s-8u,3s-12u)>k_0\) by \eqref{calc:144h}. Distinct grades in the valuation basis make the substitution an isometry for the additive valuation and give the asserted inverses on the truncated multiplicative groups. Transfer \(\Lambda=\theta/M\) by this substitution. This is a genuine ordinary label at \(\gamma\) on \(m=(s+1)/2\), since \(m\ge k_0\). For strict inequality both characters are trivial there. For equality \(s=6u+1\) the bound on the odd lines also kills the formal correction on \(U^m\), since \(m-1=3u>2u\). The supplementary correction is trivial there as well. The ordinary phase transports unchanged by the trace power sums through the fourth power, since the changes have relative grade \(>k_0\) and \(-s+m+k_0=1\). Moreover \(\Tr_{D_*}\gamma=\Tr_D\beta\), and for all scalar probes
\begin{equation*}
\fitmath{.987\linewidth}{\frac{N_{D_*}(\gamma+t)}{N_D(\beta+t)}=1+H_t .}
\end{equation*}
In the arithmetic factor the test character therefore enters as
\[
 \chi(N_D(\beta+t))^{-1}\chi(1+H_t)^{-1}
    =\chi(N_{D_*}(\gamma+t))^{-1}.
\]
The same identity holds after dividing both norms by \(t^4\)
in the upper case. It uses the full character even when \(H_t\)
is outside its ordinary ideal. The remaining correction is
\(r_0\mathcal R\), so \eqref{calc:144g}--\eqref{calc:144i} give the signed
scalar identities with the upper reference of \eqref{calc:107c}. The centre agrees by the ground restriction of \(M\), and the Swan and irreducibility follow from the line recovery in \eqref{calc:140e}. This proves the fixed-input forward scalar comparison. The inverse and independence of the coefficient are separate steps.

\proofstep{6}{The unramified quadratic lift}\hypertarget{proofstep:4125735}{} 

Let \(K/F\) be unramified quadratic. Extend scalars in both quartics and take the norm pullback \(\theta_K\) of the arithmetic label. The representatives \(D_2,D_4\) in \eqref{calc:144b} work unchanged over \(K\). Indeed for \(x\in DK\) in the respective ranges compare the second minor or norm of \(x+\bar x\) with the sum of those of \(x,\bar x\). The additional terms have grades at least \(2v_Dx+3u>0\) and \(4v_Dx+2u>0\), respectively. The differences are invariant, so the ground phase itself vanishes. This proves the two assertions before any restriction of a sign. In particular \eqref{calc:144h} is unchanged. The choices \eqref{calc:144c} commute with conjugation.

The label \(\theta_K\) is ordinary on \(J_s\). For \(x\) of grade at least \(L_s\), put \(v=x+\bar x,\ q=x\bar x\). As after \eqref{calc:122l}, \(2L_s\ge J_s\) and \(4L_s+w>s\) give
\begin{equation}\label{calc:144m}
\fitmath{.86\linewidth}{Q_{\theta_K}(x)=Q_\theta(v)\psi_D(-\beta q+\beta v q),
 \qquad Q_K(x)=Q(v)\psi_D(-\beta q),}
\end{equation}
where the first refinement includes the cubic and the second is purely quadratic. The second equality follows from \(\Tr(x^3)=v^3-3vq\), with the same embedded offset. Thus the formal Gaussian part has the norm identity of \eqref{calc:110a} by the formal calculation \eqref{calc:110b}--\eqref{calc:110e}.

To treat \eqref{calc:144i}, write \(Z_i=D_2^3 b_i^6/(3z_i^2)\) for its cubic argument, and for any signed ground list let \(B_\Sigma=\sum m_i B_i,\ Y_\Sigma=\sum m_iY_i\). The product of the supplementary factors is
\begin{equation}\label{calc:144n}
\fitmath{.86\linewidth}{Q(B_\Sigma)\psi_F(-E(Y_\Sigma))\,
 \psi_D\!\left(D_2Y_\Sigma-\beta e_2(B)-e_2(Y)-\sum_i m_i Z_i\right).}
\end{equation}
This follows by the polar calculation in \eqref{calc:144k}--\eqref{calc:144l}, without assuming a relation. The same expression evaluated on the conjugate pair \(t,\bar t\) gives the single factor \(\mathcal R_K(t)\). Indeed \eqref{calc:144m} gives exactly the first polar term. In the second minor of \(Y+\bar Y\) the product of the traces has positive grade, and the other cross term is \(-\Tr_{D/F}(Y\bar Y)\). This gives the second polar term, evaluating invariant arguments with the ground characters. Formula \eqref{calc:144n} is multiplicative under addition of invariant signed lists, since the two extra pair terms cancel the two polars, again with vanishing products of traces.

Represent \((\beta+t)(\beta+\bar t)\) modulo \(F^\times U_D^{k_0+1}\) by a product of ground endpoints. Apply \eqref{calc:144j}--\eqref{calc:144l} to the difference between the pair and this list. The two additional factors form a ground polynomial. All estimates hold over \(K\) and for the invariant sums in the original valuations. In particular \eqref{calc:144l} kills the argument in the ground character itself. Thus \eqref{calc:144n} is one on this relation and
\begin{equation*}
\fitmath{.987\linewidth}{\mathcal R_K(t)=
         \mathcal R\big((\beta+t)(\beta+\bar t)\big),}
\end{equation*}
where the right hand side denotes the ground character with endpoint values \eqref{calc:144i}. The total correction therefore satisfies
\(M_K(x)=(-1)^{v_{DK}x} M(N_{DK/D}x).\)
Power-basis transport through grade \(k_0+1\) commutes with this norm by multiplicativity and conjugation. Thus the compact label at \(\gamma\) lifts by precisely the unramified sign times norm pullback. Applying the scalar comparison over \(K\) proves the compact unramified quadratic inducing comparisons as in \eqref{calc:110a}, including scalar translates.
\end{proof}

\subsection{The midpoint and precision of the inverse}

\begin{lemma}[The prescribed true-midpoint law for equal increments]\label{calcs:D2.27}
For the equal-increment construction of Proposition~\ref{calcs:D2.26}, the transported compact label has a precise prescribed restriction at the true arithmetic midpoint. This restriction characterizes the inverse label, and the midpoint iteration converges uniquely; it is not replaced by an uncorrected ordinary character law.
\end{lemma}
\begin{proof}
We use \eqref{calc:144a}--\eqref{calc:144n} and write
\begin{equation*}
\fitmath{.987\linewidth}{J=(s-3u)/2+1,\qquad J'=J-1,\qquad
 n=(s+1)/2,\qquad \nu=N_D\beta,\qquad C=E(D_2\beta).}
\end{equation*}
Thus \(J'>u,\ s+J>6u,\ 2J>2u\). Write
\(g(X)=\sum_{i=0}^3g_iX^i\) with \(\partial g(\beta)\ge J\).
We use the common power-basis transport to \(\gamma\), a root of
\(P_*=P+C_2X^2-C_4X\) as in \eqref{calc:144h}. The compact label
satisfies
\begin{equation}\label{calc:145a}
\fitmath{.86\linewidth}{{\frac{\Lambda(1+g(\gamma))}
      {\psi_{D_*}(\gamma g(\gamma))}
    =\psi_F(-C g_2) .}}
\end{equation}
In particular this restriction is independent of the arithmetic
label at fixed \(\beta\). Its right side is a character on
\(U^J\) trivial in grades \(>2u\), since
\(\partial C\ge-2s-2u\) and \(2J>2u\).

\proofstep{1}{The fourth-norm supplement}\hypertarget{proofstep:4130640}{} 

First we prove that on this group the supplementary character
of \eqref{calc:144i} is
\begin{equation}\label{calc:145b}
\fitmath{.86\linewidth}{\mathcal R(1+g(\beta))=\psi_F(-C_4g_2).}
\end{equation}
Represent this unit by a signed list and a ground multiple as
in \eqref{calc:144j}, modulo grade \(\lceil2u\rceil\). In weighted division
now subtract the denominator times \(1+g(X)\). Through degree
three the series in \eqref{calc:144j} agrees with
\((1+g(\beta(1+U)))/(1+g(\beta))\) modulo grade \(2u\).
Hence the three elementary coefficients have grade at least
\(J\) modulo that precision, and
\begin{equation}\label{calc:145c}
\fitmath{.86\linewidth}{e_2(T)+e_3(T)\equiv g_2\beta^2
                           \pmod{\partial\ge 2u}.}
\end{equation}
Indeed the two cubic terms combine with coefficient four,
and the denominator error gains \(2J\).
In the following bounds take \(J_0=\min(J,2u)\), so \(J_0>u\)
and \(s+J_0>6u\). This also treats the upper endpoint of \eqref{calc:144a}.

Retain the symbols \(U_i,V_i,B_i,Y_i\) of \eqref{calc:144k}.
The fourth-power argument now gives
\begin{equation*}
\fitmath{.987\linewidth}{\partial B_\Sigma\ge3s/4+J_0/4-3u>(s-3u)/2,\qquad
 \partial Y_\Sigma\ge s/4+J_0/4-3u>-3u/2 .}
\end{equation*}
Thus \(Q(B_\Sigma)=1\), and the \(E(Y_\Sigma)\) and
\(D_2Y_\Sigma\) phases cancel by \eqref{calc:144b}.
The summed cubic in \eqref{calc:144n} has grade at least
\(-6u+(s+J_0)/2>-3u\) by the same squared power-sum identity
as after \eqref{calc:144l}, now using vanishing modulo grade \(J_0\).

Set \(W=\beta e_2(U)+e_2(V)\). In the fourth-power identity
of \eqref{calc:144l} the surviving terms are exactly \(e_2(T)+e_3(T)\).
Indeed \(p_4,p_6\) are squares of terms vanishing modulo
grade \(J_0\), and all remaining products have grade at least
\(2J_0>2u\). Thus
\(\partial(W^4-g_2)\ge 2s+2u .\)
Choose \(b=b_{g_2}\) by \eqref{calc:144c}, with zero allowed.
Both \(W,b\) have grade at least \(s/2\); the mixed fourth
powers gain \(\partial2=4e>2u\). It follows that
\(\partial(W-b)\ge(s+u)/2\), so that
\begin{equation*}
\fitmath{.987\linewidth}{\psi_D\big(-\beta e_2(B)-e_2(Y)\big)
         =\psi_D(-D_4^2 b)=\psi_F(-C_4g_2).}
\end{equation*}
For the first equality use \(-6u+(s+u)/2>-3u\). For the
second use \(\partial(D_4 b)\ge-3u+(2s+J)/4>-u/2\)
in \eqref{calc:144b} and
\(\partial(C_4(N b-g_2))\ge-12u+2s+J+2u>0\).
This proves \eqref{calc:145b}.

\proofstep{2}{The trace change}\hypertarget{proofstep:4133073}{} 

The Newton sums give
\begin{equation}\label{calc:145d}
\fitmath{.86\linewidth}{\frac{\psi_{D_*}(\gamma g(\gamma))}
       {\psi_D(\beta g(\beta))}
                =\psi_F(3C_4g_2)=\psi_F(C_4g_2).}
\end{equation}
Indeed the respective changes in the four power sums are
\(0,-2C_2,3p_3 C_2+3C_4\), and
\(-4p_3^2 C_2+4p_2C_2+2C_2^2-4p_3C_4\),
where \(P=X^4+p_3X^3+p_2X^2+p_1X+p_0\).
The two perturbations have excesses at least
\(2s-8u\) and \(3s-12u\), and \(p_3\) has excess at least
\(3u\). With each \(g_i\) contributing \(J\), a doubled
\(C_2\) term has grade at least
\(-s+J+2s-8u+4e>0\) by \(s+J>6u,\ 4e>2u\).
A \(p_3 C_2\) term has grade at least \(s+J-5u>0\).
The fourth-power-sum terms have the same or stronger bounds.
Also \(2C_4g_2\) has grade at least \(4e-12u+2s+J>0\).
This proves \eqref{calc:145d} with the actual raw trace characters.
In \(\Lambda=\theta/(r_0\mathcal R)\) the inverse of
\eqref{calc:145b} therefore cancels the change from the old trace
to the new trace. Only \(r_0(1+g(\beta))^{-1}\) remains
in the discrepancy. This fixes the minus sign in \eqref{calc:145a}.

\proofstep{3}{The formal Gaussian on the deep group}\hypertarget{proofstep:4134084}{} 

We prove
\begin{equation}\label{calc:145e}
\fitmath{.86\linewidth}{r_0(1+g(\beta))=\psi_F(Cg_2).}
\end{equation}
First, for every \(x\in F\) with \(\partial x>u\),
\begin{equation}\label{calc:145f}
\fitmath{.86\linewidth}{\psi_F(x E(D_2))=1 .}
\end{equation}
Apply \eqref{calc:144d} with \(b_x^2\) in place of the square root of \(x\).
The error grade is at least \(\partial x>0\), and
\(\partial(D_2 b_x^2)>-3u/2\). By \eqref{calc:144b} the resulting phase
equals \(\psi_D((D_2 b_x)^2)\). But
\(\Tr(z^2)=(\Tr z)^2-2E(z)\)
gains at least \(4u\), killing this phase.
All statements are immediate at zero.

For a unit increment \(t\beta^\epsilon\) of positive odd
grade, \(\epsilon=\pm1\), put \(B=1\) if \(\epsilon=-1\)
and \(B=\beta\) otherwise. After complex conjugation in the
second case, \eqref{calc:118c} uses the numerator
\begin{equation*}
\fitmath{.987\linewidth}{\sum Q(x)\psi_F(-tE(Bx)),\qquad B^2=\beta^{1+\epsilon}.}
\end{equation*}
The ordinary localization is the one of \eqref{calc:144e} for the purely
formal reference, on \(L_s,I_s\). Its polar on grade \(L_s\)
is at \(\beta+tB^2\), since the omitted trace product gains
at least \(1-s+2L_s+6u>0\). On grade \(J\) the perturbing phase
is the negative trace character of \(BD_2r_t\) by \eqref{calc:144b}--\eqref{calc:144d},
with \(r_t=b_t^2\). In fact
\(\partial(r_t B y)\ge J+(1-s)/2>-3u/2\), and the scaling
error has grade at least \(1-s+2J+4u>0\).
Thus translation by grade \(J\) selects exactly the coset
\begin{equation}\label{calc:145g}
\fitmath{.86\linewidth}{x_t+\pp_D^{J'},\qquad
 x_t=\frac{BD_2r_t}{\beta+tB^2},\qquad
 \partial x_t\ge(s+1)/2-2u\ge L_s .}
\end{equation}
The zero argument uses centre zero.

If an increment is changed by \(t'\beta^\epsilon\) of grade
\(k'>u\), the extra phase is constant on every such coset.
The pure and mixed errors have grades at least
\(k'-s+2J'+2u=k'-u>0\) and
\(k'-s+L_s+J'+3u\ge k'-u/2>0\), respectively.
Hence the ratio of sums is precisely the perturbing phase
at \(x_t\), with conjugation reversed when necessary.
Starting at zero this proves triviality on both odd lines of
grade at least \(J\). Their \(g_2\)-coordinate also gives
trivial phase: for \(\beta^{-1}\) use the monic polynomial
and the \(3u\) excess of \(p_3\). Ground units give one by
the unramified discriminant character.

For an even missing grade \(k\equiv2\bmod4,\ k\ge J\), use
\eqref{calc:107q} with
\begin{equation*}
\fitmath{.987\linewidth}{y=t\beta^\epsilon,\quad z=t'\beta^\epsilon,\quad
          \partial y=1,\quad \partial z=k-1\ge J'>u .}
\end{equation*}
The unit is \(1+yz/(1+y+z)\). The factor at \(z\) is one
by the zero-centre calculation. By \eqref{calc:145g} its formal character is
\begin{equation*}
\fitmath{.987\linewidth}{\psi_F\left(\pm t' E\left(\frac{D_2 r_t\beta^\epsilon}{1+y}\right)\right)
       =\psi_F\left(\pm tt' E\left(\frac{D_2\beta^\epsilon}{1+y}\right)\right).}
\end{equation*}
The second equality is \eqref{calc:144d}, with error grade at least \(k\).
Let \(d=1+t^4\nu^\epsilon\). Since
\(\beta^4/(-\nu)\equiv1\) relatively through grade \(2u\),
\((1-y^2)^2/d\) agrees with one to that precision. Expand
\((1+y)^{-1}=(1-y)/(1-y^2)\) and use \eqref{calc:144d} once more to
remove \(1-y^2\) with scalar \(d^{-1}\). The mixed polar
has grade at least \(k+1-u>0\). This leaves
\begin{equation*}
\fitmath{.987\linewidth}{\psi_F\left(\pm\frac{tt'}d\left(
          E(D_2\beta^\epsilon)+t^2 E(D_2\beta^{2\epsilon})
                                      \right)\right).}
\end{equation*}
For the second term use \eqref{calc:144d} with root \(\beta^{2\epsilon}\)
and scalar \((-\nu)^\epsilon\); the scaling error has grade
at least \(k+2\). Its phase is one by \eqref{calc:145f}, since the ground
coefficient now has grade \(k+2\). In the first term set
\(c_\epsilon=(-\nu)^{(\epsilon-1)/2}\). The same scaling
argument with root \(\beta^{\epsilon-1}\) and scalar
\(c_\epsilon\), with error of grade at least \(k\), gives
\begin{equation*}
\fitmath{.987\linewidth}{\psi_F\left(C\,\frac{tt'c_\epsilon}d\right).}
\end{equation*}
The sign is immaterial since the doubled argument has grade
at least \(4e+k-2u>0\).

Finally \(yz/(1+y+z)\) can be replaced by
\(yz(1-y+y^2-y^3)/d\) modulo grade \(>2u\). Dropping \(z\)
in the denominator costs grade \(2k-1>2u\); replacing
\(1-y^4\) by \(d\) costs at least \(k+2u\).
In the power basis modulo the same precision one reduces by
\(\beta^4=-\nu\), since all nonleading terms have excess
at least \(2u\). Only the first numerator term contributes
to \(g_2\), giving precisely \(tt'c_\epsilon/d\) to the
required precision. This proves \eqref{calc:145e} on all the generators.
The two characters are continuous and products of increments
of grade at least \(J\) already agree with their additive sums
through grade \(2u\). The generation of \eqref{calc:107q} therefore proves
\eqref{calc:145e} on all of \(U_D^J\). Combining \eqref{calc:145b}, \eqref{calc:145d} and \eqref{calc:145e}
proves \eqref{calc:145a}.

\proofstep{4}{Fixed-input inversion of the displaced comparison}\hypertarget{proofstep:4139139}{} 

We use \eqref{calc:144a}--\eqref{calc:144n}, with \(w=3u\) odd. Write
\begin{equation*}
\fitmath{.987\linewidth}{H=(s-w)/2,\quad J_s=H+1,\quad
 L_s=\lceil(s-4u)/2\rceil,\qquad H>u.}
\end{equation*}
We compare two arithmetic labels \(\theta,\theta'\) ordinary on \(J_s\) at the same \(\beta\), and denote their total corrections by \(M,M'\). The polynomial displacement \eqref{calc:144h} is common.

Suppose \(\theta'/\theta\) kills \(U_D^{R+1}\) with \(L_s\le R\le H\). We claim that
\begin{equation}\label{calc:145h}
\fitmath{.86\linewidth}{(M'/M)|_{U_D^R}=1 .}
\end{equation}
On grade \(L_s\) write the quotient at \(1+x\) as \(\psi_D(-\beta a x)\), where \(v_D a\ge A=s-w-R\ge H\). Indeed \(2L_s\ge J_s\) permits additive duality. Thus \(Q'(x)/Q(x)=\psi_D(\beta ax)\) on this ideal, and we choose the corresponding representative for the new formal offset. At \(\beta+t\), translation of the formal Gaussian by \(Y_t=\beta a/(\beta+t)\) changes its value by the inverse of \(\Psi_t(Y_t)\). This translation lies in the residual group since \(A+\max(0,4h-s)\ge L_{\max(s,4h)}\). The supplementary change in \eqref{calc:144i} is just \(\psi_D(\beta a b'_t)\). The ratio at \(\beta\) is \(Q(a)^{-1}\), and it is one on ground scalars.

For either odd unit line let $T$ be the ground parameter,
$\epsilon$ the increment, and $k=\partial\epsilon>0$.
On the lower line put $\epsilon=T/\beta$, $t=T$, $B=a$, and $g(T)=b_T$.
On the upper line put $\epsilon=T\beta$, $t=1/T$, $B=\beta a$, and
$g(T)=T b_{1/T}$.
At \(T=0\) put \(g(0)=0\). Below, \(Y_t-a\) has grade at least \(A+k\ge J_s\) and its polar against \(a\) is killed since \(2A+k-s+w>0\). Above, \(Y_t\) itself has grade at least \(A+k\). Thus \(Q(Y_t)=Q(a)\) below and \(Q(Y_t)=1\) above. Using \(b_t\) of \eqref{calc:144c} and \(b'_t\) of \eqref{calc:144f}, the resulting value of \(M'/M\) at the unit \(1+\epsilon\) is exactly
\begin{equation}\label{calc:145i}
\fitmath{.86\linewidth}{\psi_F\left(T E\left(\frac{B}{1+\epsilon}\right)\right)
   \psi_D\left(\frac{B D_4 g(T)}{1+\epsilon}\right).}
\end{equation}
This includes the identity at \(T=0\).

For the first argument the grade is at least \(s-4u-2R+k\). For the second argument the grade plus \(w\) is at least
\begin{equation}\label{calc:145j}
\fitmath{.86\linewidth}{b_{\rm low}(k)=3s/4-3u-R+k/4,\qquad
 b_{\rm up}(k)=3s/4-3u-R+3k/4,}
\end{equation}
respectively. If \(k\ge R\), the first bound is at least \(H-u>0\), and both last bounds are at least \(3(H-u)/4>0\). Ground multiples of four are already settled. For a grade \(N\ge R\) with \(N\equiv2\bmod4\), if \(N>R\), the same estimates at grade \(k=N-1\) show constancy under adding a change of that grade to a grade-one increment. The detailed argument below covers this assertion together with the boundary \(N=R\), in which case the separate estimates at \(k=R-1\) might not suffice.

Take increments \(\epsilon,\delta\) on the same line of grades \(1,k=N-1\) and parameters \(T,V\), respectively. Compute \eqref{calc:145i} on
\begin{equation}\label{calc:145k}
\fitmath{.86\linewidth}{\frac{(1+\epsilon)(1+\delta)}
                                     {1+\epsilon+\delta}.}
\end{equation}
The denominators are units. This covers \(N=2\) as well, even when the two increments add to zero. For the first phase, compare \(E(B/(1+\epsilon+\delta))\) separately with each of the two original terms, weighting those differences by \(T,V\). A relative change of grade \(d\ge1\) in the argument changes \(E\) by a term of grade at least \(2\partial B+2u+d\), by its polar and pure estimates. Thus the two resulting errors both have grade at least
\begin{equation}\label{calc:145l}
\fitmath{.86\linewidth}{s-4u-2R+1+k\ge H-u>0 .}
\end{equation}
For the second phase first replace both denominators by \(1+\epsilon+\delta\). The two errors, including \(w\), are bounded below by \(b(1)+k\) and \(b(k)+1\), respectively. These are positive on either line: \(b_{\rm low}(k)\ge3(H-u)/4-1/4\), and \(b_{\rm low}(1)+k\ge3s/4-3u-3/4>0\) since \(s>5u\) and \(u>1\) in \eqref{calc:144a}. Indeed \(2w\ge s-1\ge10e\) forces \(w\ge5\).

For the remaining numerator difference, on the lower line \eqref{calc:144c} implies
\begin{equation*}
\fitmath{.987\linewidth}{\partial(g(T+V)-g(T)-g(V))
                  \ge\partial g(T)+u/2 .}
\end{equation*}
Take fourth powers; the error relative to the grade of \(T\) gains \(2u\) and every mixed coefficient is divisible by two. On the upper line \(g(T)^4\equiv T^3\) through the same relative grade. The two cubic cross terms give instead the bound
\begin{equation*}
\fitmath{.987\linewidth}{\partial(g(T+V)-g(T)-g(V))
        \ge\partial g(T)+\tfrac14\min(2u,k-1).}
\end{equation*}
Both bounds also hold for \(T+V=0\) without dividing by that sum. The lower phase therefore has margin
\(b_{\rm low}(1)+u/2\ge (2H-u+1)/4>0.\)
The upper phase has the larger margin if the minimum is \(2u\); otherwise its margin is
\(b_{\rm up}(1)+(k-1)/4\ge3(H-u)/4+1/4>0 .\)
This proves \eqref{calc:145k} has value one without separately killing the phases at grade \(R-1\). In particular there is no exception at \(R=H\equiv2\bmod4,\ w=3H-1\). The argument treats both unit lines.

The leading digits of \eqref{calc:145k} exhaust the indicated even grade by varying the two residues. Thus \eqref{calc:145h} follows by the two odd lines, the ground grades and successive cancellation. If instead \(\theta'/\theta\) already kills \(U_D^{L_s}\), the two corrections agree everywhere directly by \eqref{calc:144g}--\eqref{calc:144i}, since \(b'_t\) belongs to the residual lattice and the quadratic refinements agree there.

Consequently \(\omega_\beta=M|_{U_D^{J_s}}\) is independent of the arithmetic label. Under the multiplicative transport of \eqref{calc:144h}, identify compact labels trivial on \(U_{D_*}^{s-w+1}\) with their pullbacks \(\Gamma\) on \(D\). The image on such labels is exactly
\begin{equation}\label{calc:145m}
\fitmath{.86\linewidth}{\Gamma(1+y)=\psi_D(\beta y)\omega_\beta(1+y)^{-1}
                           \quad(v_D y\ge J_s).}
\end{equation}
Indeed begin with any arithmetic label ordinary there and iterate \(\theta_{r+1}=\Gamma M_\beta(\theta_r)\). The ordinary law is preserved, and \eqref{calc:145h} lowers the grade killed by successive quotients by one until \(L_s\), after which the corrections coincide. The same contraction gives uniqueness. By \eqref{calc:145a}--\eqref{calc:145e} this condition is precisely \eqref{calc:145a}.
Conversely \eqref{calc:145a} forces triviality on \(U_{D_*}^{s-w+1}\)
since \(s-w>2u\). Thus the inverse applies to every label
with this prescribed restriction at the polynomial \eqref{calc:144h}.
\end{proof}

\begin{proposition}[Precision and inversion for the displaced equal-increment field]\label{calcs:D2.28}\label{calc:146h}
The displaced equal-increment polynomial and prescribed character law are compatible at the precision needed for intrinsic field recovery and inversion on classes. Together with the strict-pair construction, they give a bijection at every odd minimum Swan conductor \(s>10e\), preserving determinants, all signed scalar factors, and all unramified quadratic induction tests. Other quadratic tests retain their separately established ranges.
\end{proposition}
\begin{proof}
Keep \eqref{calc:144a}, \(w=3u\) odd, and put
\begin{equation*}
\fitmath{.987\linewidth}{r=s-4u,\qquad n=(s+1)/2,\qquad J=(s-3u)/2+1,\qquad
 W_0=\min(s-\lfloor2u\rfloor,s+1-J),\qquad W_1=s+1-J=(s+3u)/2 .}
\end{equation*}
In particular \(3u<W_0\le W_1,\ 4u<W_1,\ W_0\ge n\). For two arithmetic
polynomials \(P=X^4+p_3X^3+p_2X^2+p_1X+p_0\), write
\([\Delta p_i]=\partial\Delta p_i+(4-i)s\).
At a precision \(3u<W\le W_1\), use the following bounds.
\begin{equation}\label{calc:146a}
\fitmath{.86\linewidth}{[\Delta p_i]\ge W\quad(i=0,1,3),\qquad
 [\Delta p_2]\ge W-u .}
\end{equation}
This weaker requirement on the second coefficient allows
the shift \(C_2X^2\) to be inverted near the lower endpoint.
As \(W-u>2u\), such a change preserves the equal-increment
condition. Indeed the linear, quadratic and cubic coefficients
of \(P(\beta(1+X))/\beta^4\) have grades \(3u,\ge2u,\ge3u\)
respectively, and \(2\Delta p_2\) has excess \(>3u\).
The exact linear grade persists by the distinct valuation classes
of the derivative terms. The fields remain totally ramified by
odd \(s\) and the Newton polygon.

Under the power-basis identification, a product of elements
of grades \(i,j\) changes only in grade \(\ge i+j+W-u\),
by weighted monic division. For elements \(x\) of grade \(v\),
trace, second minor and norm satisfy
\begin{equation}\label{calc:146b}
\fitmath{.86\linewidth}{\partial\Delta\Tr x\ge v+W,\qquad
 \partial\Delta E(x)\ge2v+W-u,\qquad
 \partial\Delta N(x)\ge4v+W-u .}
\end{equation}
The last two assertions follow from the multiplication matrices
by cancellation of the basis weights in each principal minor.
For the stronger trace estimate use
\(-p_3,p_3^2-2p_2,-p_3^3+3p_3p_2-3p_1\) on the three powers
and the \(3u\) excess of \(p_3\). The trace of a product of two
fixed-coordinate inputs gains \(W\) as well, because the product
error gains a further \(3u\) on taking the trace.

Take arbitrary representatives \(D_i,\widetilde D_i\) in \eqref{calc:144b}
on the two sides. Put
\begin{equation*}
\fitmath{.987\linewidth}{d=\tfrac12\min(W-3u,u)>0 .}
\end{equation*}
Then
\begin{equation*}
\fitmath{.86\linewidth}{\partial\Delta D_2\ge-2u+d,\qquad
 \partial\Delta D_4\ge-3u+d .}
\end{equation*}
For the first, the two defining phases agree on grades \(v>-u-d\)
since \(2v+W-u>0\), and the trace evaluation with the transported
\(D_2\) agrees there since \(v-2u+W>0\). This range belongs
to the original domain \(v>-3u/2\). The trace annihilator
gives the stated bound. For the second, use \(v>-d\),
where \(4v+W-u>0\) and \(v-3u+W>0\). The conductor exponent
\(1-3u\) makes these dual inequalities valid for nonintegral
thresholds as well.

Consequently
\begin{equation}\label{calc:146d}
\fitmath{.86\linewidth}{\begin{aligned}
 \partial\Delta C_2+2s&\ge 2r+4d,\\
 \partial\Delta C_4+3s&\ge 3r+4d,\\
 \partial\Delta C+2s &\ge-2u+2d,\qquad C=E(D_2\beta).
 \end{aligned}}
\end{equation}
Indeed the four gains on changing a norm argument by \(d\)
above its lower bound are \(d+3u,2d+2u,3d+3u,4d\).
All are at least \(4d\), as is \(W-u\). For \(E\), use the
\(3u\) polar gain and the \(2u\) pure gain, along with \eqref{calc:146b}.

Here are two consequences.

\noindent\(\bullet\)\enspace The map \(P\mapsto P_*=P+C_2 X^2-C_4 X\) is invertible
  on equal-increment polynomials up to full excess \(W_1\)
  in the following sense. Given a target \(Q\), iterate
  \(P_{\rm new}=Q-C_2(P)X^2+C_4(P)X\), starting at \(Q\),
  with any representatives. Successive inputs initially satisfy
  \eqref{calc:146a} at some \(W>3u\), since \(2r>2u,\ 3r>3u\).
  For \(W\le4u\), the two correction differences in \eqref{calc:146d}
  have excess strictly above \(W-u,W\), respectively.
  Indeed \(2r+2(W-3u)-(W-u)=2r+W-5u>0\) and
  \(3r+2(W-3u)-W=3r+W-6u>0\).
  Thus below or at \(4u\) the next precision can be taken to
  be at least \(\min(W_1,W+2(r-u))\). Above \(4u\) even the
  quadratic coefficient has the full precision, since
  \(2r+2u-W_1=3(s-5u)/2>0\).
  Thus after finitely many steps the target is attained to
  full excess \(W_1\), enough for the midpoint pairing.
  Conversely two outputs agreeing in full excess \(W\)
  with \(3u<W\le W_1\) have inputs satisfying \eqref{calc:146a} there.
  Start at the minimum of \(W,2r+u,3r\) and improve using
  \eqref{calc:146d} in the same way. At \(W=W_1\) this even gives full
  input excess \(W_1\). Two inputs agreeing to full excess
  \(W_1\) give outputs agreeing to full excess \(W_1\).
  This deals also with changes of the representatives.

\noindent\(\bullet\)\enspace For outputs agreeing to full excess \(W_0\le W\le W_1\),
  the prescribed discrepancies \eqref{calc:145a} agree on corresponding
  increments of grade \(v\ge J,\ v+W\ge s\). Indeed
\begin{equation*}
\fitmath{.987\linewidth}{\partial(\Delta C\cdot g_2)\ge v-2u+2d
          \ge \min(s-5u,s-W-u)>0 .}
\end{equation*}
The last strict inequality follows from \(W\le W_1\)
  and \(s>5u\). At equal target polynomial to precision \(W_1\)
  this gives independence of the midpoint law. The use of the
  raw power coordinates \(\gamma\) instead of those in a normalized
  uniformizer does not change this conclusion. For inversion of
  the generator the two basis identifications differ on an
  element of grade \(v\) by grade at least \(v+W\), by polynomial
  transport and the valuation-basis property. This is beyond
  the cutoff of \eqref{calc:145a}.

\proofstep{1}{Prescribing the compact restriction}\hypertarget{proofstep:4151800}{} 

We use a compact polynomial \(Q\) with increments \(u,u,u\).
Choose any inverse arithmetic polynomial as above, to precision
\(W_1\), to define the right side of \eqref{calc:145a}. Write \(\mathcal E_Q\)
for this character in the compact coordinates. It is well defined
by \eqref{calc:146d}. The discrepancy of a compact label is its quotient
by the raw ordinary phase. The desired prescription is equality
of this discrepancy with \(\mathcal E_Q\) in grade \(J\). We show
that every compact class in this family has a prescribed presentation,
and that two prescribed presentations of one class have polynomials
agreeing to full excess \(W_1\).

Set
\begin{equation}\label{calc:146e}
\fitmath{.86\linewidth}{i_0=s+1-W_0=\max(J,\lfloor2u\rfloor+1),\qquad
 n\le W_0\le W_1,\qquad 2i_0\ge n .}
\end{equation}
The last inequality follows from \(n\le3u+1,\ u>1\).
Full excess in the coefficient of grade \(-s\) is the same as
in the normalized uniformizer, by the reversal and scaling argument
of \eqref{calc:143a}. A companion change of full excess \(W\ge W_0\) preserves
all three increments by \eqref{calc:146a}. On grade \(J\), formulas
\eqref{calc:116d}--\eqref{calc:116e} apply with error bounds
\begin{equation*}
\fitmath{.987\linewidth}{-s+2W+J,\quad -s+W+2J,\quad -s+2W}
\end{equation*}
all positive, by \(W\ge n,\ 2J>2u,\ s-W\le i_0-1<2J\).
The last-column pairing at grade \(i\) has annihilator \(s+5-i\).
Whenever the discrepancy agrees with the target at
\(s+1-W\), for \(W_0\le W<W_1\), their quotient is additive
on grade \(J\). Indeed \(2J>s-3u\), and the label is
ordinary on grade \(i_0\le 2J\) since the target is trivial there.
The pairing therefore gives a change of excess at least \(W\)
matching the old target on grade \(J\). By \eqref{calc:146d} the new target
agrees with the old one on grade \(s-W\). This improves the
agreement by one grade.

Start with an ordinary presentation at \(J=n-\lfloor3u/2\rfloor\)
from Proposition~\ref{calcs:D2.20}. The targets are trivial at \(i_0\), so iteration gives
the prescription. Conversely from a prescribed presentation make
one companion change starting at \(W_0\) to obtain the ordinary
law at \(J\). This identifies its family and \(u\) by Proposition~\ref{calcs:D2.20}.
If \(W_0=W_1\) the target is already trivial on the whole group.

Two isomorphic prescribed presentations thus have the same \(u\).
We first use ordinary precision \(n\) from \eqref{calc:111c}, then the pairing
at \(i_0\) to obtain full excess \(W_0\). Indeed both labels
are ordinary there and the errors at excess \(n\) are positive by
\(2i_0\ge n\). At each full excess \(W\) from \(W_0\) to \(W_1-1\),
the prescribed discrepancies agree at \(s-W\) by \eqref{calc:146d}.
The pairing forces full excess \(W+1\). These comparisons identify
the transported type at the second coefficient by compact separation
as in \eqref{calc:116a}. Conversely transport at full excess \(W_1\) preserves
the prescribed law, since the pairing then vanishes on grade \(J\)
and \eqref{calc:146d} applies.

\proofstep{2}{The inverse on isomorphism classes}\hypertarget{proofstep:4154865}{} 

For a fixed arithmetic character, any two choices of ordinary
coefficient on grade \(J\) differ relatively by at least
\(H=s+1-3u-J=(s-3u)/2>u .\)
Their polynomials agree to full excess \(H+3u=W_1\) by the other
three distances and the valuation basis. Conversely that excess
forces one root closer than relative grade \(u\), since
\(W_1>4u\). Krasner identifies the fields, and the remaining three
distances force relative grade at least \(H\) for the close root.
Hence the ordinary law at \(J\) persists in either direction.
By \eqref{calc:140e} the arithmetic line and its field are intrinsic up to
conjugacy. The displaced polynomials for two choices agree to full
excess \(W_1\) by \eqref{calc:146d}. Transport the first compact type to the
second coefficient by the companion construction. Their centres and
all signed scalar tests agree by \eqref{calc:144a}, hence the labels agree by
compact separation at a common coefficient. This proves independence.

For surjectivity take a prescribed compact presentation and invert
its polynomial to full excess \(W_1\). Transport the compact type
to the actual output polynomial \eqref{calc:144h} of this inverse. The
prescription persists by the preceding paragraph on transport,
so \eqref{calc:145m} gives an arithmetic character. For injectivity, equal
compact classes imply full excess \(W_1\) for their prescribed
polynomials, and hence for the two arithmetic polynomials by
\eqref{calc:146d}. Identify the fields and use the second coefficient for
both arithmetic characters by the preceding nearest-root argument.
Now choose the same representatives in \eqref{calc:144b}. The compact outputs
have identical coefficient and their labels agree by compact
separation. Uniqueness in \eqref{calc:145m} identifies the arithmetic
characters. This proves both assertions on classes.

\proofstep{3}{Compatibility with scalar twists}\hypertarget{proofstep:4156745}{} 

Take a scalar \(\chi\) of height \(0<h<s/4\) and ordinary
coefficient \(t\). The compact translate is ordinary at \(\gamma+t\)
on the matrix group of grade \(n\), since \(n>2h\). The arithmetic
translate on the same field \(D\) is ordinary on grade \(J\) at
\begin{equation}\label{calc:146f}
\fitmath{.86\linewidth}{\beta'=\beta+t+q,\qquad q=D_2 r_t+D_4 b_t .}
\end{equation}
Indeed on this grade the four elementary norm increments have
grades at least \(J+3u,2J+2u,3J+3u,4J\), all \(>2h\),
and the third has grade \(>4h\). For the second use
\(J-2h>-3u/2,\ 2J-4h+4u>0\) in \eqref{calc:144b}, \eqref{calc:144d}. For the
fourth use \(J-h>-u/2,\ 4J-4h+2u>0\) in \eqref{calc:144b}, \eqref{calc:144c}.
This gives \eqref{calc:146f} on the entire group. The two summands of
\(q\) have relative grades against \(\beta\) at least
\(A=s/2-2u>u/2\) and \(3A/2\), respectively. The choices of
\(D_i\) in the fixed field are unchanged.

Evaluate the polynomial of \(\beta'\) at \(\beta+t\).
In the product of the four conjugate differences the term using
no \(q\) vanishes. Apart from \(N_D q\), the terms have excess
at least
\(\min(3A+u,A+3u)>s/2 .\)
Here excess means adding \(4s\) to the grade of the value.
By the pure and mixed norm bounds of \eqref{calc:144h},
\begin{equation*}
\fitmath{.987\linewidth}{P_{\beta'}(\beta+t)\equiv C_2t^2+C_4t
                       \pmod{\text{excess }\ge n}.}
\end{equation*}
Indeed the second mixed term has excess at least \(5A+2u>s/2\);
the pure approximation errors have excess at least \(4A+4u\)
and \(6A+2u\). Comparing the displaced polynomial at \(\beta+t\)
to \(P_*(\beta)\) now cancels the linear term in \(t\).
The other terms \(2C_2t^2,2C_2\beta t\) have excess at least
\(4e+2s-8u>s/2\). By the valuation basis at \(\beta+t\)
this proves full polynomial agreement
\begin{equation}\label{calc:146g}
\fitmath{.86\linewidth}{P_{\beta'}(X)+C_2X^2-C_4X\equiv P_*(X-t)
                       \pmod{\text{excess }\ge n}.}
\end{equation}
For tame and unramified twists use \(t=q=0\).
Ordinary transport and compact separation identify the translated
compact classes because their centres and signed scalar tests
agree. The lower scalar twists thus act compatibly. Two choices
of a minimal member in one scalar orbit differ by such a twist,
since a higher scalar has strictly larger slope and equality
of slopes is impossible. This extends the bijection by twisting
to the whole orbit, preserving the indicated tests by twisting
the tests.

\proofstep{4}{Exhaustion above \(10e\)}\hypertarget{proofstep:4159266}{} 

For the remaining equidistant fields \(s>6u+1\), put
\(K=\lceil3u/2\rceil\). Then \(s>4K\), by oddness of \(3u,s\),
and Proposition~\ref{calc:131a} applies in both directions. Its companion changes of
excess at least \(n>3u\) preserve equal increments, by the
derivative and second coefficient argument of \eqref{calc:146a}. In
particular imposing the ordinary grade \(J\) of Proposition~\ref{calcs:D2.20} on its
compact classes does not change this family. Indeed one can
start from its ordinary compact coefficient and use the two
adaptations of Proposition~\ref{calcs:D2.20}, each at least of excess \(n\). Conversely
every such adapted presentation qualifies for \eqref{eq:calculation-77}.
Thus \eqref{calc:144a}--\eqref{calc:146a} and Proposition~\ref{calc:131} cover disjoint parts of the intrinsic
equal-increment alternative. For the other alternative use
\eqref{calc:143a}, including its identification with the earlier block
construction when \(s>6j\).

For every finite \(F/\mathbf Q_2\), \eqref{calc:129a} and Propositions~\ref{calcs:D2.19} and~\ref{calcs:D2.20} exhaust both sides, proving the asserted bijection, including the scalar-twist orbits. On the range of Proposition~\ref{calcs:D2.16}, the constructions agree by the same family descriptions and the overlap there.\end{proof}

\chapter{The two norm calculations for quadratic pairs}\label{ch:norms}

The scalar comparison fixes a coefficient in the norm expansion.
For a quadratic test there are two possible orders of the depths,
and the corresponding expansions agree on a boundary. We compare
them first on either side of the boundary and then at the midpoint.
Tame cubic restriction allows us to include primitive tests.

\section{The lower comparison and the two orders of depth}\label{app:D3}\runningguide{Part \thepart\quad\S\thesection\qquad The lower comparison and the two orders of depth}

With the scalar coefficient fixed, we distinguish the two orders of the depths in the quadratic integral before removing the scalar part of the test. The simultaneous calculation with the conjugate distances in \S\S\ref{app:D4}--\ref{sec:end-D4} uses the identities of this chapter.

\subsection{The lower bound and the conjugate distances}

\begin{proposition}[The lower quadratic comparison above ten times the ramification index]\label{calcs:D3.1}
Let \(a\) be the least conjugate increment of a matched source of
odd minimum Swan conductor \(s>10e\) in Proposition~\ref{calc:146h}.
For an odd quadratic core of Swan conductor \(b\) and a scalar
translate of height \(h\), put \(k=\max(s/4,h)\). The signed
comparison holds if
\begin{equation}\label{calc:147a}
\fitmath{.86\linewidth}{3b<4k+a.}
\end{equation}
This includes the displaced equal-increment presentation and every
translate when \(3b\le s\).
\end{proposition}
\begin{proof}
Write \(t=b/2\). We have \(a=j\) for a strict pair and \(a=w/3\)
for equal increments. As in \eqref{calc:139a}, the signed
normalization is the quotient by the two
standard factors of the translated source and its further twist
by the determinant of the quadratic core.

In both families \(s>5a\). Write \(u=k-t\). Then
\begin{equation}\label{calc:147b}
\fitmath{.86\linewidth}{k>5a/4,\qquad
 u>k/3-a/6>\max(k/5,a/4),\qquad 8u>2k-a .}
\end{equation}
Thus \(2u+a/2>t,\ 4u>t,\ u+3a/4>t/2\), and the bounds
\(2u+3a/4>k/2,\ 4u+a/2>k,\ 6u+3a/4>k,\ 8u>k\)
of the compact calculation still hold. We use \eqref{calc:21} with the compact coefficient. The only point requiring verification is
that the original source label is ordinary at the first unit of
grade at least \(8u\). Once this holds the norm expansion in
\eqref{calc:139c} and the calculation after \eqref{calc:139d} give \eqref{calc:139b} with the
compact reciprocal. No common quadratic inducing field for the
test is used.

\proofstep{1}{Strict closest pair}\hypertarget{proofstep:4163375}{} First suppose the source has a strict closest pair. 

For \(s>6j\) use the block proof of \eqref{calc:139a}. Otherwise use
\eqref{calc:141a}--\eqref{calc:143a}, absorbing a lower scalar in the source by \eqref{calc:143h}.
Write \(\beta,\alpha\) for the relative and quartic coefficients
of \eqref{calc:141b}, respectively, and take \(q=0\) after absorption, or \(v_Fq=-h=-k\) for an upper scalar.
The compact label is ordinary on \(U^{2j+1}\) by \eqref{calc:142g}
and \eqref{calc:143a}. Indeed \(8u>2j\) by \eqref{calc:147b} and the
actual grade is integral. This argument uses the prescribed
restriction at the displaced coefficient.

On the arithmetic side the high quadratic over \(P\) has depth
\(H=2k-j>3j/2\). If \(t<j\), use the high quadratic formula
in \eqref{calc:139a} with low depth at most \(t\), since \(2H>3t\).
The high reciprocal trace in normalized \(P\)-units has grade
at least \(2k+l/2-j>2j\), which kills the coefficient of
grade at least \(-2t\). The compact answer is one as well since
\(k-2t+3j/4>0\). If \(t>j\), then
\(2H-3(2t-j)=4k-3b+j>0\). We use the same coefficient and
restriction calculation as \eqref{calc:139a}. It still applies since
\begin{equation*}
\fitmath{.987\linewidth}{2k-3t+l/2>0,\qquad
          3k-4t+l/2>(k-2j)/3+l/2>0 .}
\end{equation*}
In particular the displaced scalar coefficient can still be
replaced by \(q\), yielding the reciprocal at \(\beta+q\).

The remaining change is exact over \(P\). In the notation of
\eqref{calc:141b}, the compact reciprocal trace minus the relative one is
\begin{equation*}
\fitmath{.987\linewidth}{\frac{p+D_0+2q}{N_q^*}-\frac{p+2q}{N_q}
      =\frac{D_0(A-q^2)}{N_q N_q^*}.}
\end{equation*}
Both denominators have \(P\)-grade \(-4k\). The difference
has grade at least \(4k-2j\), and after multiplication by the
quadratic test determinant \(N\) this is at least
\(4u-2j>-j\) by \eqref{calc:147b}. This proves equality in the raw phase.
Equality \(t=j\) is excluded by parity.

\proofstep{2}{Equal increments}\hypertarget{proofstep:4165207}{} Now suppose the conjugate increments are equal. 

Here \(a<2e\) and the wild image of the permutation group is
the four-group, with one positive break \(a\), by \eqref{calc:140e} and
its proof. This includes the possible nonnormal tower.
After the odd tame Sylow restriction the two breaks of a
quadratic flag are both \(a\) in the scaled units of \eqref{calc:139a}.
For \(s>6a+1\) use Proposition~\ref{calc:131} with
\(K_0=\lceil3a/2\rceil\), since \(3a\) is odd and
\(s>4K_0\). The proof of \eqref{calc:139d} then applies unchanged.
For \(w=1\) the cutoff \eqref{calc:107r} suffices since \(s>10e>6w\).
In this undisplaced case \(k>3a/2\), and
\(8u-2a>4k/9>1\) because \(k>5e/2\). Thus the original
proof works there.

In the remaining interval \(5a<s\le6a+1\) use the arithmetic
coefficient \(\beta\) and compact coefficient \(\gamma\) of
\eqref{calc:144h}. Absorb the lower scalar by \eqref{calc:146g}, as in \eqref{calc:139a}.
Thus \(q=0\) or \(v_Fq=-h=-k\), and the compact coefficient is
\(\gamma+q\). On the arithmetic side \(\theta(\chi\circ N_D)\)
has Swan \(4k-3a\). Indeed for \(h>a\) the pullback has Swan
\(4h-3a\), and for \(h\le a\) it has Swan at most \(a\).
The raw coefficient \(\beta+q\) is valid on
\(I=\lfloor2k-a\rfloor+1\) by \eqref{calc:139c}, in both scalar orders.
All the arithmetic estimates of \eqref{calc:139a} still hold since
\(4k-3a>2a\), \(k-2a+3a/4>0\), and \(8u>2k-a\).
The result uses the arithmetic reciprocal at \(\beta+q\).

By \eqref{calc:145a} the compact label at \(\gamma\) is ordinary at
every grade \(v>2a\) with \(v>(s-3a)/2\). This includes the first
unit by \eqref{calc:147b}. The scalar in the shifted compact label is ordinary
there by the estimates at the start of this calculation.

Finally compare the two reciprocal traces as minus logarithmic
derivatives at \(-q\). The denominator \(P(-q)\) has
\(\partial\)-grade \(-16k\), the relative change has grade
at least \(8k-8a\), and the numerator change has grade at least
\(\min(4e-8a-4k,-12a)\). Multiplication by the test
determinant of grade \(-8t\) gives error grades at least
\(8u+4k-5a,\qquad 8u+4k+4e-8a,\qquad 8u+8k-12a ,\)
respectively, using the trace gain \(3a\) in the denominator
term. All are positive by \eqref{calc:147b} and \(4e>2a\).
This proves \eqref{calc:139b} in the common ground character and finishes
\eqref{calc:147a} after restoring the matched scalar factors.
\end{proof}

\begin{proposition}[The joint comparison controlled by conjugate distances]\label{calcs:D3.2}
Let the arithmetic source be a quartic character induction of odd
Swan conductor \(s\). For a test induced from a ramified quadratic
\(H/F\) of break \(j\), suppose that the core has odd Swan conductor
\(b\ge3j\) and that
\begin{equation}\label{calc:148a}
\fitmath{.86\linewidth}{2j\le K,\qquad K<w\le2K,\qquad
           \max b_{ij}\le K,\qquad s>4K,\quad 1\le K\le4e.}
\end{equation}
Then the signed comparison holds with the scalar correction for
the core and every scalar translate.

More generally, for any source of Proposition~\ref{calc:131a}, the
comparison holds for every translate of an odd core of Swan
conductor \(b\) in the following two cases. For induction from a
ramified quadratic of break \(j\), it suffices that \(b\ge3j\)
and \(s>8j\). For a primitive quadratic core, it suffices that
\(3s>8b\).
\end{proposition}
\begin{proof}
We first extend \eqref{calc:127i} to \eqref{calc:148a} with the scalar
correction of Proposition~\ref{calc:131}. The main issue is \eqref{calc:126b}.
We retain the value of \(2\) in the Gaussian. The new
estimates use only elementary minors at the centre.

Put \(f=K/4\le e,\ A=w/4,\ g=A-f>0,\ B=j/2\le f\). We retain the notation \(D,H,E,\beta,c,q,d,z,t,U,\Phi\) of \eqref{calc:121a}--\eqref{calc:121b},
with the arithmetic test offset as in \eqref{calc:128a} if \(b<4j\).
Thus \(t>4f\). Choose a quadratic tower with first break \(i\)
and second break \(b'\ge i\) using the closest pair. In the
absence of a quadratic intermediate we will make the odd tame
extension of \eqref{calc:127a} for the estimates. In the following calculations
breaks after such an extension are divided by its ramification
index, and valuations extend \(v_F\). Put
\begin{equation*}
\fitmath{.987\linewidth}{I=i/2,\qquad C=b'/4,\qquad A=I+C,\qquad
             I\le2C,\quad C\le f,\quad g\le\min(I,f).}
\end{equation*}
We allow \(I>f\). In the notation of \eqref{calc:127a} the trace
gains satisfy
\begin{equation}\label{calc:148b}
\fitmath{.86\linewidth}{\begin{gathered}
 \begin{aligned}
   r=B/2       &\quad\text{if } B<I, & 2\ell=r       &\quad\text{if } r<C,\\
   r=B-I/2     &\quad\text{if } B>I, & 2\ell=2r-C    &\quad\text{if } r>C,\\
   0\le r\le B/2 &\quad\text{if } B=I, & 0\le2\ell\le r &\quad\text{if } r=C.
 \end{aligned}\\
 W=A+\ell,\quad \Gamma_1=I+r-B,\quad \Gamma_2=2(C+\ell-r),\\
 \Gamma=\min(\Gamma_1,\Gamma_2),\qquad \Gamma_0=g-B+2\ell.
\end{gathered}}
\end{equation}
Here \(M=RH\) in the quadratic tower \(D/R/F\), allowing the
étale product, and \(r\) is the trace gain from \(M\) to \(R\).
These are the subgroup and different formulas of \eqref{calc:127a}.
In particular \(2\ell\le B\), using \(A>B\) when \(r>C,B>I\).
Write \(T_i=e_{i,E/H}\). The quadratic decomposition of \eqref{calc:127a}
gives \(vT_2(y)\ge2v y+\Gamma\) with
\(\Gamma\ge\Gamma_0\). Indeed
\(\Gamma_1-\Gamma_0=f-C+r-2\ell\ge0\);
for \(\Gamma_2-\Gamma_0\) use \(C+f-I\ge0\) if \(B<I\),
\(C+f-B\ge0\) if \(B>I\), and the equal-break calculation
of \eqref{calc:127a} otherwise. In a product the estimates hold on setting
all but one component to zero as well.

\proofstep{1}{Testing the centre by norms}\hypertarget{proofstep:4170738}{} 

Put \(Y=(t-W)/2,\ X_0=(t-A-f)/2,\ Z=t-W-X_0\).
We use the formal Gaussian and the representative \(L\) of its
restriction to \(v y>Y\) as in \eqref{calc:126a}, and \(x_*=L/z\).
For \(v y>Y\) the traces to \(D,H,F\) have orders strictly
greater than
\[
 Y+\ell\ge(t-A)/2,\qquad Y+W-B\ge(t-B)/2,\qquad Y+W>t/2,
\]
respectively. Thus each offset cancels the half-square of the
corresponding trace by its ordinary law. For each map use the exact
identity \(\Tr(y^2)-(\Tr y)^2=-2e_2(y)\) before estimating. This gives
\[
 \Psi(y)=\psi_D(-\beta N_{E/D}y)\,
         \psi_H(-cT_2(y))\,\psi_F(-q e_{2,E/F}(y)).
\]
Since \(e_{2,E/F}(y)=\Tr_{H/F}T_2(y)+N_{H/F}T_1(y)\), the result is
\eqref{calc:127b} with \(d=c+q\). Thus
\begin{equation}\label{calc:148c}
\fitmath{.86\linewidth}{v x_*\ge X_0+\tfrac12
     \min(f-2\ell,\Gamma-\Gamma_0,A+f-2B)\ge X_0 .}
\end{equation}
Indeed test on \(v y>Z\) and lower the threshold by half the
minimum of the three margins as in \eqref{calc:127c}. There is no division
of a valuation bound by the element \(2\) here.

A sum of products from \(D,H\), each of order at least \(v_0\),
has \(T_1\) of order at least \(v_0+A\) and \(T_2\) of order
at least \(2v_0+g\). For the latter use \eqref{calc:131c}, and for cross
terms use the trace gain \(A\). This applies in particular to
\(1/z\), by geometric expansion at the unique dominant term.
For \(a\in H,\ v a\ge-(t+B)/2\), test \eqref{calc:127b} at \(y=a/z\).
Here \(v y\ge(t-B)/2>Y\). The three phases vanish with margins
at least \(A-B,g,2A-B\), respectively. In intrinsic \(H\)-grades the test ideal begins at
\(\lceil-t-B\rceil\). Its annihilator begins at
\(1-j-\lceil-t-B\rceil=1+\lfloor t-B\rfloor\).
In particular testing the closed ideal gives the strict estimate
\begin{equation}\label{calc:148d}
\fitmath{.86\linewidth}{v T_1(x_*)>(t-B)/2 .}
\end{equation}
We prove
\begin{equation}\label{calc:148e}
\fitmath{.86\linewidth}{v T_2(x_*)>t/2 .}
\end{equation}
It suffices to obtain order \(2X_0+g=t-2f\). If \(\Gamma\ge g\)
this follows from \eqref{calc:148c}. If \(r\ge C\), then
\(\Gamma_1\ge g\), since \(C\le r\) gives
\(f-C+r-B\ge0\). For \(r>C\) we have \(\Gamma_2=C\ge g\),
as \(I\le f\) in this case. At \(r=C\) we may have
\(\Gamma_2=2\ell<g\), but then \(2g\le B\).
Indeed \(I\le B\) gives \(g\le I/2+B-f\le B/2\)
from \(C=r\le B-I/2\), and \(I>B\) would give \(I\le2C=B\),
a contradiction. Hence all three margins in \eqref{calc:148c}
are at least \(g-2\ell\), proving \eqref{calc:148e} also here.

Suppose now \(r<C,\ \Gamma<g\).
Then \(2\ell=r,\ \Gamma=\Gamma_1<g\). In fact \(I\le f\)
gives \(\Gamma_2=2C-r\ge C\ge g\), while \(I>f\) implies
\(r=B/2,\ \Gamma_2-\Gamma_1=2C-I\ge0\).
Set \(m=g-\Gamma_1\). Choose \(r_d\) as in \eqref{calc:127d} for \(B\ne I\),
and as in \eqref{calc:127f} for \(B=I\). We claim that
\begin{equation}\label{calc:148f}
\fitmath{.86\linewidth}{\begin{aligned}
 0<m&\le\min(f-r,A+f-2B),\\
 v(T_2(r_d y)-dT_2(y))&\ge 2v y+v d+
                          \max(g,\Gamma_0+m).
 \end{aligned}}
\end{equation}
For unequal breaks \(m=C-f+B-r\le f-r\), and \(m\le g\).
We use \eqref{calc:127d}, with gain \(2\Gamma_1\). This is at least \(g\),
since \(\Gamma_1\ge I/2\). It is also at least \(\Gamma_0+m\)
since \(2g-B+r\le3\Gamma_1\), by \(g\le I\) and the two
values of \(r\). For equal breaks \(m=g-r\le f-r\), and
\(p_*=\min(C,B-r)\ge m\). The construction in \eqref{calc:127f} uses
only \(r<C\) and \(e\ge\max(C,B)\). The gain
\(\min(r+p_*,2C-r)\) in \eqref{calc:127g} is at least \(g\),
which dominates \(\Gamma_0+m=2g-B\).

Let \(d_1\) be the representative of the second minor in \eqref{calc:131f}
at scalar one. Thus \(v d_1\ge-(A+f)/2\). We have
\begin{equation}\label{calc:148g}
\fitmath{.86\linewidth}{v(L-d_1r_d)\ge X_0-t+m/2 .}
\end{equation}
We give the argument for any precision \(\nu\) when \(r<C\),
so \(2\ell=r\). It requires just
\[
 \begin{aligned}
 0\le\nu&\le\min(f-r,A+f-2B),\qquad v r_d\ge-t/2,\\
 v\big(T_2(r_d y)-dT_2(y)\big)&\ge 2v y-t+\Gamma_0+\nu .
 \end{aligned}
\]
Take \(v y>Z-\nu/2\ge Y\) in \eqref{calc:127b}. The margins for the
first and last factors at the cutoff are \(f-r-\nu\) and
\(A+f-2B-\nu\), so both are trivial on the open ideal.
The replacement of \(dT_2(y)\) by \(T_2(r_d y)\) costs a term
of order \(>2Z-t+\Gamma_0=-B\). Put \(x=r_d y\). Grouping pairs
of embeddings first over \(D\) and then over \(H\) gives
\begin{equation}\label{calc:148h}
\fitmath{.86\linewidth}{\Tr_{H/F}T_2(x)
    =e_{2,D/F}(\Tr_{E/D}x)
       +\Tr_{D/F}N_{E/D}x-N_{H/F}T_1(x).}
\end{equation}
Here \(2v x>-A+f-r-\nu\), so the last two terms have order
strictly greater than \(f-r-\nu\) and \(A+f-2B-\nu\),
respectively. Also \(v\Tr_{E/D}x>(-A+f-\nu)/2\ge-A/2\).
By \eqref{calc:131f} we obtain \(\Psi(y)=\psi_E(-d_1r_d y)\).
The annihilator of this open ideal now gives
\[
 v(L-d_1r_d)\ge-W-Z+\nu/2=X_0-t+\nu/2.
\]
With \(\nu=m\), \eqref{calc:148f} proves \eqref{calc:148g}.

Now \(T_2(d_1r_d/z)\) has order at least \(2X_0+g\) by \eqref{calc:148f}
at \(y=d_1/z\) and the product estimate preceding \eqref{calc:148d}.
On restoring \(x_*\), the pure error gains \(m+\Gamma=g\)
and the polar error gains \(m/2+W-B\ge g\).
This proves \eqref{calc:148e} in the last case.

\proofstep{2}{Comparing the actual and formal integrals}\hypertarget{proofstep:4175106}{} 

We detail why the bounds on the centre suffice even if \(e>f\).
On \(v x\ge Y\), the estimates \eqref{calc:148d}, \eqref{calc:148e} hold for \(x\)
in place of \(x_*\) by \(W>B\) and
\(2Y+\Gamma\ge t-B-f>t/2\). For the ground second coefficient
the decomposition through \(H\) gives gain at least
\(\min(\Gamma+B,2(W-B))\ge W-f\). In particular on both sets
the ground trace and second minor have orders \(>t/2\),
by \(X_0+W>t/2,\ 2X_0+W-f>t/2\). The degree-three and
higher coefficients are ordinary by
\begin{equation*}
\fitmath{.987\linewidth}{2X_0>(t-A)/2,\qquad 3X_0+W-B>(t-B)/2,\qquad
                 3X_0+W>t/2,\qquad 4X_0>t/2 .}
\end{equation*}
The first estimate handles the source norm. Its trace reaches
the group of \eqref{calc:131e} since \(X_0+\ell\ge(s/4-A-f)/2\),
rounding in the intrinsic quartic valuation. We use \eqref{calc:122c} there
as proved in Proposition~\ref{calc:131}. In the expansion of \eqref{calc:126c} the denominator
errors and the high odd and even terms are killed by
\begin{equation*}
\fitmath{.987\linewidth}{\begin{gathered}
 4X_0+2W-A>t,\quad 5X_0+W>t,\quad 8X_0>t,\\
 6X_0+W-f>t,\qquad 4X_0+2W-B>t.
 \end{gathered}}
\end{equation*}
Indeed the sixth degree is
\(\Tr_{H/F}(T_4\bar T_2)+N_{H/F}T_3\).
The first term gains \(\Gamma+B\ge W-f\) above \(6X_0\),
and the second gains \(2(W-B)\ge W-f\). The test
trace cube is killed by \eqref{calc:148d}, the ground trace cube by
the ground trace bound, and the source trace cube cancels
as before. The scalar norm of \(T_2\) vanishes by \eqref{calc:148e}.
This gives \eqref{calc:126c} on both sets, with the Gaussian.
On \(v x\ge Y\) both supplementary phases vanish since
\(3Y+W>t,\ 4Y+B>t\).

We give the localization argument also for the asymmetric
cutoffs used below. Write
\[
 \mathcal J=\{v y>Y_+\},\qquad \mathcal B=\{v y\ge Y_-\},
 \qquad 0<Y_-\le Y_+,\quad Y_-+Y_+=t-W .
\]
Here \(Y_-=Y_+=Y\). Take \(L\) representing \(\Psi\) with the
minus sign on \(\mathcal J\) and with \(v x_*>0\), as in
\eqref{calc:148c}. For the pairing
\(\psi_E(zxy)\) the annihilators of \(\mathcal J,\mathcal B\)
are \(\mathcal B,\mathcal J\), respectively. Indeed on a
component of ramification index \(r_E\), the raw character
has conductor grade \(1-r_EW\). Thus the annihilator of grade
\(\lfloor r_EY_+\rfloor+1\) starts at
\(r_E(t-W)-\lfloor r_EY_+\rfloor=\lceil r_EY_-\rceil\).
This includes a closed middle grade.

Suppose on \(\mathcal B\) that
\(\mathcal A(y)/\Psi(y)=\psi_E(-\eta y)\) with
\(\delta=\eta/z\in\mathcal B\), as here with \(\eta=0\).
Then on \(\mathcal J\) both integrands have value
\(\Psi(y)=\psi_E(-Ly)\), since the polar form vanishes there.
Thus \(\Phi(1+y)=\psi_E((z+L)y)\)
determines the conductor on every component, since
\(v(L/z)>0\) and \(t-W-Y_+=Y_->0\).
Translating the actual variable \(1+x\)
by multiplication by \(1+y\), and the formal variable \(x\)
by addition of \(y\), gives the same multiplier
\(\psi_E((zx-L)y)\). Orthogonality therefore restricts both
integrals to \(x_*+\mathcal B\). This entire coset gives units
\(1+x\) since \(v x_*>0\). Now use the two different
coordinates on this coset. For \(y\in\mathcal B\),
\[
 \frac{\mathcal A(x_*+(1+x_*)y)}{\mathcal A(x_*)}
 =\Psi_*(y)\psi_E(-\eta y),\qquad
 \Psi_*(y)=\frac{\Psi(x_*+y)}{\Psi(x_*)}
          =\Psi(y)\psi_E(zx_*y).
\]
The additive integral of \(\Psi_*\) over \(\mathcal B\) is nonzero.
Its squared absolute value
for additive Haar measure is
\(\vol(\mathcal B)\vol(\mathcal J)\), by taking the difference
of the two variables and using \(\mathcal B^\perp=\mathcal J\)
and the triviality of the centred phase on \(\mathcal J\).
Since \(\Psi_*(y)\psi_E(-\eta y)=\Psi_*(y-\delta)/\Psi_*(-\delta)\),
translation on \(\mathcal B\) gives
\[
 \frac{K_E(\Phi,z)}{G_E(z,U)}
    =\frac{\mathcal A(x_*)}{\Psi(x_*)}\,
      \frac{1}{\Psi(-\delta)\psi_E(-\eta x_*)}.
\]
The change has unit Jacobian. The remaining positive measure
constants cancel in the normalized phases. At \(\eta=0\) this proves
\eqref{calc:126d} without estimating any individual half-square
with \(f\) in place of \(e\).

\proofstep{3}{Identifying both supplementary phases}\hypertarget{proofstep:4177421}{} 

For precision we verify the changes to \eqref{calc:127a}. In the estimates
there use \(f\) as lower bound for the order of the integer
\(2\) and as upper bound for \(B,C\). Retain \(I\le e\)
and \(I\le2C\). The two inputs from Proposition~\ref{calc:131} are \(v d_1\ge -(A+f)/2\) and the ground projection \eqref{calc:125c} to precision
\(g=A-f\), by \eqref{calc:131b}--\eqref{calc:131d} and the proof of \eqref{calc:122i}.
The latter applies to the exact relation with two conjugate
shifts as in \eqref{calc:125c}, since \(v\beta\ne v d\).

Put \(R_0=g-B/2\). If \(R_0\le0\), the fourth norm is killed
by \(4X_0+B>t\). Each margin in \eqref{calc:148c} is at least \(g-2\ell\)
since \(\Gamma\ge0,\ 2g\le B\). Thus \(3v x_*+W>t\),
using also \(v x_*\ge X_0\) when \(g\le2\ell\).
The ground norm supplement vanishes by \(t>2A+2f-B\),
and \eqref{calc:125c} kills the cubic as in \eqref{calc:127a} since
\(t+B>A+3f,\ s/4>4f\).

For \(R_0>0,\ B\ne I\) we have \(r<C\). For \(B<I\),
use \(r=B/2,\ I\le2C\), distinguishing \(I\le f\) and
\(I>f\); for \(B>I\), use \(C>f+B/2-I\ge B-I/2\).
Then \(2\ell=r\ge B/2,\ \Gamma\ge\Gamma_0\ge R_0\),
\(f-r\ge R_0,\ A+f-2B\ge R_0\).
Also \(\Gamma_1\ge R_0\) and \(\Gamma_1\le I\le e\),
so the quadratic digit construction of \eqref{calc:127d} is valid.
Take \(\nu=R_0\) in the argument of \eqref{calc:148h},
since \(\Gamma+\Gamma_1\ge\Gamma_0+R_0\). This gives the
precision of \eqref{calc:127e} even when \(\Gamma\ge g\).
For \(R_0>0,\ B=I\), use \(C>f-B/2\ge B/2\ge r\).
Then \(\Gamma=r<g,\ m=g-r\ge R_0\), and
\eqref{calc:148g} gives the precision of \eqref{calc:127h}.

In both cases
\[
 p=\max(R_0,g-2\ell)
 =\begin{cases}R_0&B\ne I,\\g-r&B=I,\end{cases}
 \qquad v(L-d_1r_d)\ge X_0-t+p/2 .
\]
The second-minor identity \eqref{calc:148h} is essential here.
The half-square argument at \eqref{calc:127e} would cost the full \(e\).
The square approximation \(r_d^2\) to \(d\)
has relative precision at least \(p\), and the norm approximation
\(N_{E/H}r_d\) to \(d^2\) at least \(2R_0\), by \eqref{calc:127d}
and \eqref{calc:127f}. On replacing \(L\) by \(d_1r_d\), the mixed
fourth norm terms gain \(W-B\ge2R_0\) in odd degrees, and
\(p+\Gamma\ge2R_0\) in degree two. The pure error gains
\(2p\ge2R_0\). These estimates use the lower order
\(X_0-t\) even if the approximant has greater order.
Thus the error in \(N_{E/H}L\) after substitution of
\(N_D(d_1)d^2\) has order at least \(4(X_0-t)+2R_0\).
Adding \(v d\), subtracting \(vP_\beta(-d)=-4t\), and adding
the trace gain \(B\) leaves at least \(t-4f>0\). The phase is
\begin{equation*}
\fitmath{.987\linewidth}{\psi_H\left(-N_D(d_1)d^3/P_\beta(-d)\right).}
\end{equation*}
This is the norm character in \eqref{calc:122h} by the partial fractions
of \eqref{calc:121b}. The cubic error has order above its conductor at least
\[
 3(X_0-t)+p/2+2t+W
     =(t-A-3f+2\ell+p)/2\ge(t-4f)/2>0 .
\]
Thus its phase is \(\psi_E(-d_1^3 d\,r_d/(3z^2))\).
At equal breaks the trace to \(D\) gains \(B\) by the
geometric expansion since \(r_d\in D\), killing this phase
by \(t>A+3f-2B\). The ground cubic is trivial by \eqref{calc:125c}
since \(g\le B\). At unequal breaks the square comparison
of \eqref{calc:125c} gains \(\Gamma_1+r\ge I\ge g\) by tracing from
\(M\) to \(R\) as in \eqref{calc:127a}, and the doubled cross terms gain
\(e\ge g\). Thus for the sum \(S\) of \eqref{calc:125c},
\begin{equation*}
\fitmath{.987\linewidth}{v\left(S-\Tr_{E/D}(d\,r_d/z^2)\right)
          \ge (s/4+g)/2>(A+3f)/2 .}
\end{equation*}
This gives the scalar-presentation cubic in \eqref{calc:122h}.

For a quartic without a quadratic intermediate, the tame cubic
of \eqref{calc:127a} gives \(i=b'=w/3\) in the original scale.
All valuation bounds just used apply after this extension.
The representative \(L\) persists by the trace and square
calculation in \eqref{calc:127a}. For \(d_1\) use \eqref{calc:131f} directly.
On \(v y>-A/2\) the difference between the second minor
of the trace and the trace of the second minor is a sum of
polars of distinct conjugates, of order \(>0\) by the gain
\(A\). Thus \(d_1\) persists as well. The estimates for the
centre descend as valuation inequalities and the comparison
of additive phases descends by cubing as in \eqref{calc:127a}.
This proves over \(F\)
\begin{equation}\label{calc:148i}
\fitmath{.86\linewidth}{K_E(\Phi,z)=G_E(z,U)\,\delta_D(N_{E/D}z),}
\end{equation}
where \(\delta_D\) denotes the two supplements of Proposition~\ref{calcs:D2.10}.

For \(b\ge4j+1\) the formal identity \eqref{calc:108f}--\eqref{calc:109i} now gives
the signed comparison as after \eqref{calc:127i}. For \(3j\le b<4j\)
one has \(k=\max(s/4,h)>K\ge2j\), so the test argument
\eqref{calc:128a} and \eqref{calc:105j}--\eqref{calc:105l} applies, using \eqref{calc:148i} for the
source. Its compact character is ordinary on orders \(>k/2\)
as required. Scalar moves on the source are valid by Proposition~\ref{calcs:D2.10}.
This proves the assertion of \eqref{calc:148a}.

\proofstep{4}{Ramified and primitive tests across the family}\hypertarget{proofstep:4182017}{}

For any source of Proposition~\ref{calc:131a}, enlarge \(K\) if necessary while
retaining \(s>4K,\ K\le4e\). Its bijection is compatible on
overlaps by Proposition~\ref{calc:131}. If \(w\le K\), Step~5 of the proof of
Proposition~\ref{calcs:D1.61}
gives the ramified comparison for \(b\ge4j+1\) when \(2j\le K\).
For \(3j\le b<4j\) use the small-different argument of \eqref{calc:128a},
which uses \(k>w,\ k>2j\). For ramified induction with \(s>8j\),
choose the larger of the original \(K\) and \(2j\).
For a primitive test with \(3s>8b\), pass to the tame cubic of
Proposition~\ref{calcs:D1.52} with ramification
index \(r_0\). There the test is induced with \(r_0 b=3j\).
Use \(K'=\max(r_0K,2j)\) in \eqref{eq:calculation-77}.
Indeed \(K'\le4r_0 e\) by the quadratic break bound over
the cubic field, and \(4K'<r_0s\) by \(3s>8b\) and \(4K<s\). The wild
different and increments scale by \(r_0\), the tested Swan is
\(r_0s\), and \(r_0s>8j\). We use a true midpoint coefficient on
the arithmetic source before extending. It remains valid on the
tame extension by the trace and higher norm estimates preceding
\eqref{calc:128b}. The arithmetic comparison there now uses \eqref{calc:148i} or
the preceding small-different case. After division by the two
standard factors, the comparison with the cube of the compact
relative root and descent are exactly \eqref{calc:128b}, since
\(r_0k>2j\), the source arguments \(U_i\) are ordinary and the
remaining estimates concern the test alone. This gives the
comparison without a compact tame base change.
\end{proof}

\begin{proposition}[All odd cores from the enhanced block field]\label{calcs:D3.3}
For an enhanced block with odd \(s>6j\) and \(l>j\), every irreducible odd-Swan core induced from its first quadratic field has the signed rank-two comparison after all scalar translates. That inducing field need not have least break among the test representation's inducing fields.
\end{proposition}
\begin{proof}
Use the tower \(D/P/F\) of \eqref{calc:137b}, with breaks \(l,j\)
and wild different \(w=2j+l\). Write \(\beta\) and \(\Lambda\)
for the compact quartic coefficient and its field label.
Write \(T_0=\Ind_{P/F}\xi\) for the irreducible odd-Swan core and
put \(b=\Sw_F T_0,\ t=b/2\).
For \(b\le2j\) use \eqref{calc:139a} on the block, and for \(b\ge4j+1\)
use Propositions~\ref{calcs:D2.11} and~\ref{calcs:D2.17}. We treat
\begin{equation}\label{calc:149a}
\fitmath{.86\linewidth}{2j<b<4j.}
\end{equation}
Move a scalar of height \(h<s/4\) to the enhanced source by
\eqref{calc:133a} and Proposition~\ref{calcs:D2.16}, preserving the field \(P\). If \(s/4<h<t\),
absorb the scalar in the core line and choose its coefficient anew.
Its pullback has Swan \(2h-j<b-j\), so the core Swan is unchanged.
Thus either the scalar is absent or \(h>\max(t,s/4)\). In the latter
case write \(q\) for its ordinary coefficient. In the former take
\(q=0,\ \chi=1\). Write
\begin{equation*}
\fitmath{.987\linewidth}{k=\max(s/4,h)>3j/2,\qquad z=\beta+q,\qquad
 \Gamma=\Lambda(\chi\circ N_D),\qquad \delta=|k-t|>0 .}
\end{equation*}
All extended orders in this proof are normalized by \(v_F\) unless
a different valuation is specified. Denote the two orders \(k>t\)
and \(k<t\) by lower and upper respectively. In the upper case
\(q=0\). Let \(c\) be a true arithmetic ordinary coefficient for
\(\xi\) on \(P\)-grades \(>(b-j)/2\), so \(v_P c=-b\). Put
\(p=\Tr_{P/F}c,\ n=N_{P/F}c\), using \(p,n\) here
only as test symbols.

\proofstep{1}{Exact compact coordinates}\hypertarget{proofstep:4185804}{} 

In the genuine compact core one can choose a coefficient \(c_N\)
with field \(F[c_N]\), label \(\lambda_N\), and
\begin{equation}\label{calc:149b}
\fitmath{.86\linewidth}{n_N=n,\qquad p_N=p+\alpha,\qquad v_F\alpha=-j,}
\end{equation}
where \(\alpha\) is an ordinary coefficient of \(\kappa=\omega_{P/F}\).
Let \(\pi\) be a uniformizer of \(F\) and put
\(a=(b+1)/2,\ Q=\lfloor b/4\rfloor\).
The central restrictions \(\lambda_N|_F=\kappa\xi|_F\) on
\(U_F^{Q+1}\) give \(v_F(p_N-p-\alpha)\ge-Q\) in the old coordinates,
since \(Q+1>j/2,\ 2(Q+1)\ge a\) and \(2(Q+1)>(b-j)/2\).
Scalar tests through height \(Q\) give \(n_N/n\in U_F^{Q+1}\)
as in \eqref{calc:105j}. Indeed the arithmetic middle grade
\(I_0=\lceil(b-j)/2\rceil\) satisfies \(I_0>Q\) and
\((I_0+j)/2>Q\), so both norm and trace increments are killed.
The compact determinant on the ordinary matrix group has grade
at least \(\lceil a/2\rceil>Q\).

In the chain basis of \(1,\pi^a c_N\) replace the last companion
column by \((-\pi^{2a}n,\pi^a(p+\alpha))^{\mathsf T}\).
The changes have grades \(\ge Q+2,a-Q\), hence chain grade
\(\ge a+1\). The polynomial stays Eisenstein since \(t>j\).
Scaling back preserves the ordinary matrix character. Matching the
two valuation bases changes each nonzero field element relatively
by chain grade at least \(a\), hence the extended compact group
is the same. Restrict its character to the new field. This proves
\eqref{calc:149b} without identifying the two fields.

\proofstep{2}{Scalar comparison at fixed norm}\hypertarget{proofstep:4187376}{}

For \(x\in F\) put \(h_x=\max(0,-v_Fx)\). We claim
\[
 \lambda_N(1+x/c_N)=\xi(1+x/c)
                  \qquad\bigl(h_x<(b-j)/2\bigr).
\]
Choose a scalar \(\eta_x\) ordinary at \(x\), trivial for integral
\(x\). On \(v_Py\ge I_0\) the norm of \(y\) has ground grade
at least \(I_0>h_x\) and its trace has grade at least
\(\lceil(I_0+j)/2\rceil>h_x/2\). Thus the pullback at
\(1+y\) is \(\psi_P(xy)\). The normalized middle sums for
\(c+x\) and \(c\) agree term by term. On the compact ordinary
group the determinant shifts the coefficient to \(c_N+x\),
since the quadratic term has grade at least \(a>h_x\).
Comparing the two standard quotients and cancelling
\(\psi_F(2x)\) gives
\[
 \frac{\lambda_N(1+x/c_N)}{\xi(1+x/c)}
   =\eta_x\left(\frac{n+xp+x^2}{n+xp_N+x^2}\right)=1 .
\]
Indeed the increment has order at least \(b-j-h_x>h_x\).
This argument uses the actual middle grade \(I_0\) even for
\(b<3j\).

For \(b>4j\) the column calculation also works with \(p_N=p\),
since \(j\le Q\) makes \(\kappa\) trivial on \(U_F^{Q+1}\).
Then one can identify \(c_N\) with \(c\) in \(P\).
The same comparison applies whenever \(v_P(x/c)>j\).
Writing a unit in \(U_P^{2j+1}\) as \(a_0(1+x/c)\), the
valuation basis gives \(a_0\in U_F^{j+1}\) and
\(v_P(x/c)\ge2j+1\). This recovers the common label on that
group in \eqref{calc:18}.

\proofstep{3}{Scalar references and arithmetic reduction}\hypertarget{proofstep:4188559}{} 

Write
\begin{equation}\label{calc:149c}
\fitmath{.86\linewidth}{F_i=z^2+p_i z+n,\qquad
 Z(X)=\begin{cases}N_D(1+X/z)&k>t,\\
                    N_D(1+z/X)&k<t,\end{cases}
 \quad Z(c_i)=\ell_i(1+x_i/c_i),\qquad i=A,N,}
\end{equation}
where \(c_A=c\) and \(p_A=p\). The norms of polynomials use all four conjugates. The
decomposition uses the valuation basis \(1,c_i^{-1}\) with
\(\ell_i,x_i\in F\). Let \(G=N_D z\) below and \(G=1\) above.
We use full root numbers below and divide both by the common
\(w_F(T_0)^4\) above. With
\begin{equation*}
\fitmath{.987\linewidth}{L_i=\begin{cases}\psi_D(2z+p_i)&k>t,\\
                      \psi_D(2z)&k<t,\end{cases}}
\end{equation*}
the compact and arithmetic expressions respectively are
\begin{equation}\label{calc:149d}
\fitmath{.86\linewidth}{\frac{L_N}{\Gamma(F_N)\lambda_N(G Z(c_N))},
  \qquad
  \frac{L_A}{\Gamma(F_A)\xi(G Z(c))\kappa(\ell_A)}.}
\end{equation}
Moreover \(v_P(x_A/c)>j\).
For the compact expression use the two resultants in \eqref{calc:25} and
\eqref{calc:105d}, including \(K_F(\chi,q)^8=1\) in the scalar-leading case.

For the arithmetic expression apply \eqref{calc:132b} with the correction
\eqref{calc:138c} when \(l<2j\). These computations hold here even when
\(b<3j\). In the absence of a scalar only the raw coefficient
of the odd core and the distinct depths are used. With a scalar
one has \(2h>b\) and \(h>3j/2\), precisely the strict bounds in
\eqref{calc:132c} and \eqref{calc:138b}. The ground projection \eqref{calc:138d}--\eqref{calc:138e}, or \eqref{calc:132d}
when \(l\ge2j\), gives \(\kappa(\ell_A)\) and \(v_P(x_A/c)>j\).
Indeed above, \(Z(c)=P_\beta(-c)/c^4\). Below, \(G\) is a norm
from \(P\), and for \(d=q+c\) in the scalar-leading case one has
\(d^4/N_{P/F}(d)^2\in U_P^{2j+1}\) since
\(v_P(c/q)>0\). These operations preserve the projected character
and the indicated bound in the valuation basis \(1,c^{-1}\).

For clarity the scalar-leading fourth power \eqref{calc:132e} remains valid
at \(h>3j/2\). Its true-coefficient Tate argument is unchanged.
For \(x=q\) or \(d\), the increment \((1+\Delta/x)^4-1\) has
grade \(>h-j/2\) by \(v_P(\Delta/x)\ge h-j\), \(v_P2\ge j\).
The omitted orders \(h-2j,2h-4j,3h-5j\) are all \(>-j\).
The surviving quadratic term agrees for \(q,d\) as in \eqref{calc:132e}.
At \(q\) the exact induction identity is
\begin{equation*}
\fitmath{.987\linewidth}{\lambda_{P/F}K_P(\chi_P,q)
 =K_F(\chi,q)^2\, w_F(\kappa\chi)/w_F(\chi).}
\end{equation*}
The square of the last quotient is \(\psi_F(c_\kappa^2/q)\)
by the scalar calculation used in \eqref{calc:130d}. Its square in turn is
one since \(e+h>2j\). This proves the fourth-power assertion by
\eqref{calc:86b} and gives \eqref{calc:149d} by transitivity as in \eqref{calc:132f}.

\proofstep{4}{The ordinary differential with fixed norm}\hypertarget{proofstep:4191279}{} 

Choose \(\lambda\) in the algebraic closure with order \(t\) and put
\begin{equation*}
\fitmath{.987\linewidth}{u_i=\lambda c_i,\quad P_i=\lambda p_i,\quad N=\lambda^2 n,\quad
 r=t-j>0,\qquad r+\delta>j/2 .}
\end{equation*}
Thus \(u_i,N\) are units, \(v_F P_A\ge j/2\) by the trace ideal
and \(v_F(P_N-P_A)=r\). In \(Z(u/\lambda)\) the coefficients of
\(u^i\) below or \(u^{-i}\) above have orders at least
\begin{equation}\label{calc:149e}
\fitmath{.86\linewidth}{i\delta+g_i,\qquad
        (g_1,g_2,g_3,g_4)=(w/4,j/2,w/4,0)}
\end{equation}
by \eqref{calc:139c} for the tower. Reduce in the basis \(1,u_i^{-1}\) by
\(u_i^2=P_i u_i-N\). Let \(\mathcal L(P_i)=\ell_i\) and
\(\mathcal M(P_i)=\lambda\ell_i x_i\) be the two coefficients.
They are polynomials in \(P_i\) with integral coefficients,
using only unit denominators \(N\). The first is a principal unit.
Both differences between \(P_A\) and \(P_N\) have order \(>j\).
Indeed for degrees one through three use \(r+i\delta+g_i>j\).
For degree four the first derivatives of the two reduced coefficients
at \(P_A\) have order at least \(j/2\). Modulo \((2,P)\) the
derivatives vanish, as is seen by squaring the reduction of
\(u^{\pm2}\). Thus the linear contribution has order
\(\ge r+4\delta+j/2>j\) and the rest has order
\(\ge2r+4\delta>j\). In all degrees the nonlinear terms of the
two differences have order at least
\begin{equation}\label{calc:149f}
\fitmath{.86\linewidth}{2r+\delta>t-j/2.}
\end{equation}
The scaling is only for estimates. After undoing it the two terms
of \(\mathcal L+\mathcal M/u_A\) and their Taylor pieces lie in
\(P\), so one can use the raw trace conductor on their sum.

Consequently \(\kappa(\ell_N/\ell_A)=1\),
\(v_F(x_N/c)>j/2\), and the relative change from \(Z(c)\)
to \(\ell_N(1+x_N/c)\) has order \(>j\).
Thus \(h_{x_N}<t-j/2\). Apply step~\hyperlink{proofstep:4187376}{(2)}
at \(x_N\) and the central restriction at \(G\ell_N\).
Here \(\kappa(G)=1\) by transitivity of the norm.
The only test term left is therefore
\begin{equation*}
\fitmath{.987\linewidth}{\xi\left(\ell_N(1+x_N/c)/Z(c)\right).}
\end{equation*}
It is ordinary since \(j>(b-j)/4\). By \eqref{calc:149f}, multiplication by
\(c\) sends every nonlinear term to order \(>-j/2\), killed by
\(\psi_P\). For the linear part take a variable \(\tau\) with
\(\tau^2=0\). At trace \(p+\tau\alpha\) and norm \(n\) the root
lifting \(c\) is \(c+\tau\epsilon\), where
\((c-\bar c)\epsilon=c\alpha\). In the reduction
\(Z(c)=\ell_A+\ell_A x_A/c\), differentiating the basis
element \(1/c\) contributes \(-\ell_A x_A\epsilon/c^2\).
Subtract this contribution to vary just the two coefficients.
Multiplying by \(c/Z(c)\) gives the ground exponent
\begin{equation}\label{calc:149g}
\fitmath{.86\linewidth}{\Tr_{P/F}
  \left[\left(cZ'(c)/Z(c)+\frac{x_A}{c+x_A}\right)\epsilon\right].}
\end{equation}
The second summand traces to \(\alpha x_A^2/N_{P/F}(c+x_A)\),
of positive order since \(v_F(x_A/c)>j/2\).

Finally the quartic increment
\(F_N/F_A-1=\alpha z/F_A\) has order at least
\(k-j>k/2-j/4\). It reaches the enhanced grade
\((s+1)/2-j\). When \(h=k\) its norm trace is ordinary
for \(\chi\) and all higher norm terms are killed, by \eqref{calc:139c}:
the first order is \(\ge k-j+w/4>k/2\), and the others
are \(\ge2(k-j)+j/2,3(k-j)+w/4,4(k-j)>k\).
Thus \(\Gamma(F_N/F_A)\) contributes the ground exponent
\begin{equation}\label{calc:149h}
\fitmath{.86\linewidth}{\Tr_{D/F}(\alpha z^2/F_A).}
\end{equation}
For every conjugate \(z_m\), holding \(z_m\) fixed, we have
\[
 \frac{\epsilon z_m}{z_m+c}+
 \frac{\bar\epsilon z_m}{z_m+\bar c}
 =\frac{\alpha z_m^2}{z_m^2+pz_m+n},
 \qquad \epsilon+\bar\epsilon=\alpha .
\]
Below, the corresponding term of \eqref{calc:149g} completes this sum to
\(\alpha\). Above, the logarithmic derivative of \(1+z_m/c\)
contributes exactly its negative. Hence \eqref{calc:149g} and \eqref{calc:149h} together
give \(4\alpha\) below and zero above, precisely the exponent of
\(L_N/L_A\). This proves \eqref{calc:149d} gives equal signed factors.
\end{proof}

\subsection{Equality at the bound and primitive tests}

\begin{lemma}[Equality in the lower comparison bound]\label{calcs:D3.4}
Under the source and test hypotheses of Proposition~\ref{calcs:D3.1},
the signed comparison holds in either scalar order also at
\begin{equation}\label{calc:150a}
\fitmath{.86\linewidth}{3b=4k+a,\qquad k=\max(s/4,h).}
\end{equation}
Thus the strict bound in \eqref{calc:147a} may be replaced throughout
by \(3b\le4k+a\).
\end{lemma}
\begin{proof}
First suppose \(k=h>s/4\). Then \(a=3b-4h\) is odd and
\(a<2e\) in either family. Retain \(u=k-t\). Then
\(u=k/3-a/6>\max(k/5,a/4)\), so in particular
\(8u>2k-a\). In the compact evaluation only
\(2u+a/2=t\) needs attention. Since the scalar dominates,
the normalized reciprocal \(q/z\) of the compact coefficient
is \(1+y\) with \(\partial y>0\). The second minor
\(E(1+y)\) has grade strictly above \(2a\), by
\(E(1)=6,\ 4e>2a\), the gain \(2a\) for \(E(y)\) and the
trace polar. Thus the degree-two term in the other norm is
still killed. Every other compact estimate of \eqref{calc:147a} is strict.

\proofstep{1}{A strict restriction estimate in rank two}\hypertarget{proofstep:4196490}{} 

Use the finite \(2\)-group calculation of
Lemma~\ref{calcs:D1.4}. Let \(Z\) be
two-dimensional of depth \(D\), with determinant of depth
strictly smaller than \(D\). For a ramified quadratic \(M/B\)
of break \(i<D\), the choices there can be made to satisfy
\begin{equation}\label{calc:150b}
\fitmath{.86\linewidth}{v_M(a_M^2 A_{Z_M}-A_Z)>-3D-i,\qquad v_M a_M=-i.}
\end{equation}
Here \(a_M\) normalizes the trace character. The strictness
is unaffected by choices of the high scalar coefficient,
since their ambiguities over \(B,M\), expressed in raw
\(M\)-units, have respective grades at least \(-3D\) and
\(-3(2D-i)/2-2i=-3D-i/2\).

If \(Z\) splits, both lines have the same integral depth
\(D\), by the determinant hypothesis. Write \(L_1,L_2\)
for their linearizers and \(L_r+\delta_r\) for the raw
linearizers on \(M\), where
\(v_M\delta_r\ge-D-i\). Then \(v_B(L_1-L_2)>-D\)
since their sum linearizes the shallower determinant and
\(v_B2>0\). Also \(v_M(\delta_1+\delta_2)>-D-i\).
Indeed on \(U_M^D\) the nonlinear norm term is killed by
the determinant, the trace reaches ground order \(>D/2\),
and the two pulled-back characters are ordinary since
\(D>(2D-i)/2\). Raw trace duality gives the assertion.
Thus \(L_1\delta_2+L_2\delta_1+\delta_1\delta_2\) has the
required strict grade. Unramified induction reduces to this
case by unramified covariance.

For ramified induction take an inducing quadratic of least
break \(d\le2D/3\), hence \(0<d<D\). In the coincident
case, or when the compositum is unramified over the two
quadratics, the omitted term is a quadratic linearizer times
a trace and has grade at least \(-2d-2D>-3D-i\), since
then \(i=d\). In the totally ramified biquadratic case use
the calculation proving the restriction bound there.
The mixed trace error has grade at least
\(-3D-i+d/2\), the pure norm error at least
\(-2D-d-\max(i,2i-d)\), and the errors in the product of
the quadratic linearizer and the trace have grades at least
\(-2D-d-i\) and \(-D-i-3d/2\). All exceed \(-3D-i\)
since \(0<d<D\) and \(i<D\). The inducing representation
is a line, so there is no upper \(A\)-term. This proves \eqref{calc:150b}.

\proofstep{2}{Arithmetic comparison after tame restriction}\hypertarget{proofstep:4198738}{} 

In \eqref{calc:150a} one has \(t>a\). Over the common odd tame Sylow
field use the ramification index to scale all depths and
breaks, suppressing this common factor in the notation.
The determinant of the low test has depth \(<t\) by
integrality and half-integral depth before tame restriction.
After restriction through the first ramified quadratic of
break \(a<t\), the restricted depth is \(D=2t-a>a\)
and the determinant still has strictly smaller depth, by
the strictly increasing subgroup function. In the block case choose the finite quotient to include
the induction and the quadratic field. A Sylow 2-subgroup
maps onto the quotient of order two. Its intersection with
the index-two kernel is a Sylow subgroup of that kernel.
Thus the compositum of the Sylow field with the original
quadratic field is precisely the tame Sylow field for the
block calculation. In the equal case the quadratic flag
is that of \eqref{calc:139a}.
The profile precisions in \eqref{calc:150b} allow independent choices
of least inducing field at the two restrictions.

For equal increments apply \eqref{calc:150b} twice. The two errors of
\eqref{calc:110g} now both have grade strictly above \(-6t-2a\).
Multiplication by the true reciprocal of grade \(4k\)
therefore kills them, since \(4k-6t+a=0\). The high scalar
inequality still has margin \(8k-12t+3a=a>0\).
The midpoint substitution, the replacement by the compact
determinant, and the displaced polynomial estimates are
strict as in \eqref{calc:147a}.

For a strict pair the high quadratic over the block field
has depth \(H=2k-a=3D/2\). It is a scalar translate of
a core of odd Swan \(S=s-2a<2H\). After the odd tame
step this core remains irreducible and of odd Swan in the
scaled units, since a splitting would give lines of the
same nonintegral break. Its inducing field of least break
\(i\) is ramified and \(0<i\le S/3<D\), by the least-break
argument in the high quadratic proof. We use this same inducing
field for the scalar translate. Its line has depth
\(2H-i\), strictly above \(3(2D-i)/2\) by \(i/2\).
Thus the high scalar calculation there works, and \eqref{calc:150b}
allows substitution of the lower coefficient since
\(2H=3D\). The high reciprocal trace substitution is also
strict, with precision
\(\min(2H-i,3H/2)>2D\).
For ambiguity of the low trace mean the compact reciprocal
trace has grade at least \(H+l/2>3D/2\) in normalized
block units. Hence the same odd-degree descent works.
The last substitutions of \eqref{calc:139a} and \eqref{calc:147a} still have
positive margins since \(2k-3t+l/2=(l-a)/2>0\) and
\(3k-4t+l/2=(k-2a)/3+l/2>0\).
This proves \eqref{calc:150a} for both families when the scalar dominates.

\proofstep{3}{Lower equality at maximal first break}\hypertarget{proofstep:4201460}{} Consider equality in the lower scalar order. 

Now \(k=s/4\), so \(a=3b-s\) is even. In the equal-increment
case \(3a\) is odd, and in the strict case the only even
first break is \(j=2e\). Thus we have a strict pair. Absorb
the lower scalar by the proved equivariance. Again
\(u=k/3-j/6>\max(k/5,j/4)\). In \eqref{calc:21} the borderline
second minor is strictly deeper because
\(2s+2j\equiv2\pmod4\), whereas the grade of the ground
element \(E(\alpha^{-1})\) is divisible by four. Here
\(\alpha\) denotes the compact coefficient, including the
unshifted case. The compact calculation therefore holds, and the
trace substitutions after the high rank-two calculation still
have the strict margins of \eqref{calc:147a} since \(l>j\).

As above the low representation over the block field has
depth \(D=2t-j>j\), now an odd integer, with strictly
shallower determinant. The high one has depth
\(H=2k-j=3D/2\). Pass to the same odd tame Sylow field and
scale all valuations, so that \(D\) remains odd. The high
representation is irreducible, induced from a ramified quadratic
of least break \(i\le D\). For \(i<D\) the preceding argument
applies unchanged. We give the calculation for \(i=D\).

Write \(B\) for the current field, \(M/B\) for the high
inducing quadratic, \(Z\) for the low rank-two representation,
and \(C\) for the high compact coefficient over the block field,
viewed as a matrix over \(B\). We use the trace pullback of the
normalized additive character of the block field on \(B\),
of conductor exponent one because the extension is tame.
Denote the raw trace character over \(M\) by \(\psi_M\).
Write \(b_\nu\) for the raw coefficient of the high inducing
line, and \(k_M\) for an ordinary coefficient of the character
of \(M/B\). Their respective grades over \(M,B\) are
\(-3D,-D\).

For any representation of rank two and integral depth \(D\)
with shallower determinant in this finite 2-group calculation,
there is a scalar of ordinary coefficient \(L\) and depth \(D\)
whose inverse twist lowers the depth. Moreover
\begin{equation}\label{calc:150c}
\fitmath{.86\linewidth}{A_Z\equiv L^2
                               \pmod{v_B>-2D}.}
\end{equation}
For a sum the leading coefficients of the two lines agree by
the determinant. For unramified induction the trace of the
leading coefficient vanishes in the residue field by the same
argument, so it belongs to the ground residue field. Both
assertions follow using unramified covariance. For ramified
induction of least break \(d\le2D/3\), the inducing line has
Swan \(2D-d\) and its raw coefficient has grade \(-2D\).
Choose \(L\in B\) with the same leading digit. On grade
\(2D-d\) the nonlinear norm term is killed and the trace is
in ground grade at least \(D\), so the inverse twist removes
the last digit. In the high scalar coefficient the norm of
the inducing coefficient gives \(L^2\) at the leading grade,
and the product of the quadratic linearizer and its trace
has strictly higher grade since \(d<D\). This proves \eqref{calc:150c}.
It also shows that any scalar cancelling the last digit gives
the same residue.

Take the raw ordinary coefficient \(L'=L+\delta\) of the
pulled-back scalar on \(M\) from \eqref{calc:130b} at height \(D\).
That is, \(\delta=d_0r_L\), where \(d_0\) represents the
quadratic norm phase of \(M/B\). Equations \eqref{calc:130b}--\eqref{calc:130c}
give
\begin{equation}\label{calc:150d}
\fitmath{.86\linewidth}{v_M\delta\ge-2D,\quad
 \psi_M(\delta y)=\psi_B(L N_{M/B} y)\quad(v_My>D/2),
 \qquad N_{M/B}\delta\equiv-k_M L\pmod{v_B>-2D}.}
\end{equation}
The inverse twist has depth strictly below \(D\) also after
restriction, by the subgroup function at this first break.
Hence the raw high scalar coefficient of \(Z_M\) agrees
with \((L')^2\) through grade \(-4D\), by \eqref{calc:150c} and the
additive normalizer of grade \(-D\). If the pulled-back scalar
itself has lower depth, both terms are zero at this grade.

The high inducing line has depth \(2D>3D/2\), so the strict
high scalar formula over \(M\) gives exactly
\begin{equation}\label{calc:150e}
\fitmath{.86\linewidth}{\begin{aligned}
 w_M(W(Z_M)\nu)
 &=\psi_M((L')^2/b_\nu)\\
 &=\psi_B\!\left(
    L^2\frac{\Tr_{M/B}b_\nu+k_M}
                   {N_{M/B}b_\nu}\right).
 \end{aligned}}
\end{equation}
In fact the mixed term has a factor two in a phase of raw
grade at least \(-D\). For the square term of \(\delta\)
apply \eqref{calc:150d} at \(y=\delta/b_\nu\), of grade at least
\(D\). The change of sign of \(k_M\) has no effect on
the resulting integral ground exponent.

Finally the rank-two determinant comparison gives
\(v_B(\tr C-k_M-\Tr b_\nu) \ge-H/2>-D\). The high scalar comparison gives
\(v_B(\det C-N b_\nu)>-3D\), since the high coefficient
is \(N b_\nu+k_M\Tr b_\nu\) modulo terms of
grade \(\ge-3H/2\), and \(v_B\Tr b_\nu\ge-D\).
These are precisely the tame profile comparisons in the proof
cited in \eqref{calc:139a}, with no change of the compact representation.
Thus \eqref{calc:150e} equals
\(\psi_B(A_Z\tr(C^{-1}))\) by \eqref{calc:150c}.
The reciprocal trace has grade at least \(2D>3D/2\), so
the ambiguity in the low trace mean is killed. Odd-degree
descent holds as before, and the substitutions back to the
ground test determinant use \(l>j\). This proves the remaining
case of \eqref{calc:150a}. Consequently the strict inequality in \eqref{calc:147a}
may be replaced throughout by \(3b\le4k+a\).
\end{proof}

\begin{proposition}[Primitive tests beyond the lower comparison range]\label{calcs:D3.5}
For the bijection at odd \(s>10e\), a primitive quadratic core of Swan conductor \(b\) has matching signed factors after every scalar translate if \(3s>8b\). In the enhanced strict-pair family with \(s>6j\), the comparison also applies whenever \(3\max(s/4,h)>2b\).
\end{proposition}
\begin{proof}
Let \(T\) be the primitive core and write \(b=3d\), so that
\(d<2e\) by \eqref{calc:129a}. Put \(k=\max(s/4,h)\), where \(h\)
is the scalar height. In either range of the proposition we have \(k>2d\), since
\(3s>8b\) implies \(s>8d\). The case \(s>16e\) is already settled
by Proposition~\ref{calcs:D2.7}.

First consider the assertion for \(s>10e,\ 3s>8b\).
For the least increment \(a\) we may assume \(4k+a<9d\) by
\eqref{calc:147a} and \eqref{calc:150a}. Thus \(a<d\) and \(s>8a\). For equal increments
\(s>6a+1\) follows from \(s>8a\) when \(a\ge1\) and from
\(s>10e\) when \(a<1\). Thus the undisplaced construction at
\(K=\lceil3a/2\rceil\) applies by the last step of Proposition~\ref{calc:146h},
and we may use Proposition~\ref{calcs:D3.2}. For a strict pair
\(s>6j\) follows as well.
It therefore suffices to prove the stated assertion for the
enhanced block of first break \(j\) and relative break \(l>j\).
Move lower scalar twists to the source first, and write
\(z=\beta+q\) as in \eqref{calc:139a}, where \(q=0\) or \(v_Fq=-k\).
For this block we use the strict comparison \eqref{calc:139a},
whose block proof requires only \(s>6j\). Hence we may assume
\[
 4k+j\le9d,\qquad j<d,\qquad s+j<9d .
\]
Indeed \(k>2d\) gives \(j<d<2e\), so the quadratic break \(j\)
is odd. Now \(s+j\le4k+j\) is even on the left, whereas
\(9d=3b\) is odd. In particular equality \(4k+j=9d\) forces
\(k=h>s/4\). This argument applies also when \(s\le10e\).
The ratio on both sides will use the virtual test
\(W(T)=T-1-\det T\), with the translating scalar on the source.

\proofstep{1}{Choice of the arithmetic flags}\hypertarget{proofstep:4208751}{} 

Pass to a common tame odd-degree field \(K/F\) from a Sylow
two-subgroup, using finite unramified normalizations as in Proposition~\ref{calcs:D1.52}.
The rank-two source block over \(P\) is restricted to \(B=PK\).
We use \(r_0=e(K/F)\) and in the calculation over \(K\) multiply all
breaks and depths \(s,k,j,l,d\) and the absolute index \(e\)
by \(r_0\), keeping the same letters. The field \(B/K\) has
break \(j\). We use the additive character
\(\psi_B^0=\psi_K\Tr_{B/K}(\pi_P^{-j_{\rm old}}\cdot)\)
of conductor one, and raw traces from it on extensions of \(B\).
Write \(\varpi=\pi_P^{j_{\rm old}}\), of \(B\)-grade \(j\).
Put
\begin{equation*}
\fitmath{.987\linewidth}{H=2k-j,\quad H_0=s/2-j,\quad D=3d-j,\quad b_1=2d-j .}
\end{equation*}
Here \(H_0\) is the untranslated source block depth and \(H,D\)
are the high and low depths over \(B\).

We use a quadratic inducing field \(R/B\) for the source block of
break \(i\le 2H_0/3\). If the block was imprimitive over \(P\),
take an actual least-break inducing quadratic there and extend it
tamely. Its scaled break has the indicated bound by odd Swan.
If it was primitive, its projective wild four-group over the
Sylow field gives \(i=2H_0/3\) by \eqref{calc:129a}. The original arithmetic
block remains irreducible over such an odd tame extension, by
the half-integral depth. Let \(\rho\) be a true ordinary
coefficient of the translated inducing character, so
\(v_R\rho=-2H\), and put
\begin{equation*}
\fitmath{.987\linewidth}{P_A=\Tr_{R/B}\rho,\quad A_A=N_{R/B}\rho,\quad
 x=\rho^{-1},\qquad w=2j+i .}
\end{equation*}
The true high line has Swan \(2H-i\).
The test over \(K\) is induced from any of three quadratic
fields \(H'/K\) of the projective four-group, each of break \(d\)
with inducing character of Swan \(2d\). All three remain
distinct over \(B\), and their nontrivial products have break
\(b_1\) there since \(d>j\). Put \(L=BH'\).
The test over \(B\) is induced from \(L/B\) of break \(b_1\),
with inducing line of Swan \(a_1=2D-b_1=4d-j\).
When \(i=b_1\) choose \(H'\) such that the product of the
quadratic characters of \(L/B,R/B\) still has break \(b_1\).
At most one of the three choices fails this condition.

We first work under the further assumption
\begin{equation}\label{calc:151b}
\fitmath{.86\linewidth}{w=2j+i\ge2d .}
\end{equation}
\proofstep{2}{Source reciprocals and the compact phase}\hypertarget{proofstep:4211126}{} 

Take \(C=\varpi(z+\Delta)\) in the genuine compact block over
\(P\), viewed over \(B\), where \(\Delta=0\) in the absence of
the scalar and \(v_B\Delta\ge-k-j\) otherwise, as in \eqref{calc:139a}.
Write \(P_N,A_N\) for its relative trace and determinant.
Take \(a\) an ordinary coefficient of the character of \(R/B\)
for \(\psi_B^0\), of \(B\)-grade \(-i\). Then
\begin{equation}\label{calc:151c}
\fitmath{.86\linewidth}{\begin{gathered}
 v_B(P_N-P_A-a)\ge-H/2,\quad
 v_BP_A,\ v_BP_N\ge-H+i/2,\\
 v_B(A_N-A_A)\ge-2H+\min(H/2,H-i),\\
 v_B\left(\frac{P_N}{A_N}
      -\frac{P_A+a}{A_A}\right)\ge3H/2>2D .                   
 \end{gathered}}
\end{equation}
We first use the tame trace-mean calculation in
Lemma~\ref{calcs:D1.4} for
the untranslated rank-two representation of depth \(H_0\).
The determinant linearizers are \(P_{N0}\) and \(P_{A0}+a\)
on grades \(>H_0/2\). The actual high scalar profile coefficient
\(A_{N0}\) agrees with \(A_{A0}+aP_{A0}\) to grade
\(-3H_0/2\), and the trace ideal gives
\(v_B(aP_{A0})\ge-H_0-i/2\ge-3H_0/2\).
These estimates use no compact base change.
They give \(v_B P_{N0}\ge-H_0+i/2\), since \(3i\le2H_0\).
Thus \(l\ge i\) by the trace formula for the relative
quadratic break, as \(i\le4e\). In particular the compact quartic has \(w_N=2j+l\ge w\).

On a dominant translation with coefficient \(Q=\varpi(q+\Delta)\)
of grade \(-H\), the compact matrix undergoes the scalar shift
\(Q\), and the inducing coefficient can be taken to be
\(\rho_0+Q+\Delta_R\), with \(v_R\Delta_R\ge-H-i\)
by \eqref{calc:130b}. The new trace error apart from \(a\) has grade
at least \(-H/2\). The norm discrepancy has the four terms
from the old norm, \(Q(P_{N0}-P_{A0})\), the trace of
\((\bar\rho_0+Q)\Delta_R\), and \(N_{R/B}\Delta_R\),
of grades at least \(-3H_0/2,-H-\max(i,H_0/2),-3H/2,-H-i\).
This proves the first two lines of \eqref{calc:151c}.
For the last line use
\(H+i/2+\min(H/2,H-i)\ge3H/2\) and \(3H/2>2D\).
Here the first inequality follows from \(i\le H\), and
the second from \(k>2d\).

Write \(p_T,n_T\) for the genuine ground compact trace and
determinant of the primitive test. They satisfy
\(v_Kp_T\ge-d,\ v_K n_T=-3d\) by \eqref{calc:104b}.
In the unscaled ground notation the compact relative root is
\begin{equation}\label{calc:151d}
\fitmath{.86\linewidth}{\psi_F\left(n_T\Tr_{D_N/F}
                                              z^{-1}\right),}
\end{equation}
where \(D_N\) denotes the quartic compact field.
Indeed in \eqref{calc:21} the first unit has order at least
\(2k-3d>k/2\); the denominator replacement costs order
\(2k-4d>0\), giving the negative exponent.
The quartic norm at the test argument reaches its ordinary
range \(>3d/4\) by the four bounds
\begin{equation*}
\fitmath{.987\linewidth}{k-3d/2+w_N/4,\quad 2k-3d+j/2,\quad
 3k-9d/2+w_N/4,\quad4k-6d .}
\end{equation*}
These use \eqref{calc:139c} and \(w_N\ge2d\).
The central argument with \(p_T\) reaches that range as well.
After linearization the terms of degrees two through four
in the test norm vanish, since the traces of powers three
through five have orders at least \(-4d,-6d,-15d/2\)
and the coefficient orders are at least \(2k,3k,4k\).
The remaining two linear traces give
\(2n_T\Tr z^{-1}\), proving \eqref{calc:151d}.
All bounds here scale by the tame index.

\proofstep{3}{Coefficients of the restricted test}\hypertarget{proofstep:4214551}{} 

Let \(c_0\) denote the true raw coefficient on \(H'\) of
grade \(-3d\). We use \eqref{calc:130b} for the quadratic extension
\(L/H'\) of break \(j\) on this line of height \(2d\).
With raw traces from \(B\) the resulting coefficient is
\(c=\varpi(c_0+\Delta_0)\), of \(L\)-grade \(-2D\), with
\(v_L(\Delta_0/c_0)\ge2d-j=b_1\). Put \(N=N_{L/B}c\).
The relative trace gain of \(L/B\) is \(b_1\). Together with
\eqref{calc:104b} by the same tame trace-mean comparison, this gives
\begin{equation}\label{calc:151e}
\fitmath{.86\linewidth}{v_B(N-\varpi^2 n_T)
     \ge\min(-4d+j,-9d/2+2j).}
\end{equation}
Indeed the variation in the norm has relative \(B\)-grade
at least \(b_1\), and the arithmetic norm over \(K\) differs
from \(n_T\) by an element of \(K\)-grade at least \(-9d/4\).
The product of the error in \eqref{calc:151e} and \(P_N/A_N\) has positive
grade since \(v_B(P_N/A_N)\ge H+i/2\) and \(j+i/2\ge d\).

Put \(U=LR\), \(b_R=\operatorname{break}(U/R)\),
\(I=\operatorname{break}(U/L)\). Then
\begin{equation*}
\fitmath{.987\linewidth}{(b_R,I)=
 \begin{cases}
 (2b_1-i,i)&i\le b_1,\\
 (b_1,2i-b_1)&i>b_1 .
 \end{cases}}
\end{equation*}
This includes equal breaks by the choice of \(L\).
The strict inequality \(s+j<9d\) gives
\(3i\le2H_0=s-2j<3D\). Hence \(I<a_1\), since
\(b_1<D\) and \(a_1=2D-b_1\).
Apply \eqref{calc:130b} from \(L\) to \(U\), using on \(L\) the
conductor-one character \(\psi_L(\pi_L^{-b_1}\cdot)\)
and then returning to the raw character \(\psi_L\).
An ordinary coefficient of the pulled-back line on grades
\(>(2a_1-I)/2\) is \(c+\delta\), with
\begin{equation}\label{calc:151f}
\fitmath{.86\linewidth}{\delta=\pi_L^{-b_1}d_{U/L}r_{\pi_L^{b_1}c},\qquad
 v_U(\delta/c)\ge a_1-I .}
\end{equation}
Since \(a_1>I\), the line has Swan \(2a_1-I\) over \(U\)
and \(c+\delta\) has the same leading term as \(c\).
Write \(a'\) for a raw ordinary
coefficient of the character of \(U/R\), \(v_Ra'=-b_R-i\).

The high line now has depth \(2H-i=4k-w\) on \(R\), and
the test depth is at most \(2D-i=6d-w\) there.
The strict high scalar inequality follows from
\(2(4k-w)-3(6d-w)=8k-18d+w>0 .\)
Hence induction in rank zero and the high scalar formula
give the relative root over \(K\) as
\begin{equation}\label{calc:151g}
\fitmath{.86\linewidth}{\psi_R\left(x\big(N_{U/R}(c+\delta)+
                   a'\Tr_{U/R}(c+\delta)\big)\right).}
\end{equation}
All coefficients are raw for the trace from \(\psi_B^0\).
Indeed \(I+2b_1=2i+b_R\) by the break formulas above, so
\(2a_1-I+b_R=2(2D-i)\). The inducing line therefore gives the
restricted test at depth \(2D-i\), with the true midpoint
coefficient in \eqref{calc:151f}. Undoing the additive
normalization gives the displayed raw coefficients.

The \(a'\)-term in \eqref{calc:151g} has grade at least
\(2H-2D-i-b_R/2>-i\), since \(2(H-D)>2d>b_R/2\).
In the norm, the polar cross term with \(\delta\) has
grade after multiplication by \(x\) at least
\begin{equation*}
\fitmath{.987\linewidth}{2H-4D+(a_1-I+b_R)/2
                 =2H-3D+b_1/2-i>-i .}
\end{equation*}
Here \(2H-3D+b_1/2=4k-8d+j/2>0\).
The pure term \(xN_{U/R}\delta\) has at least that same
grade if \(i\le b_1\). If \(i>b_1\), its grade is at
least \(2H-4D+2(D-i)=-i-q_*\), where
\(q_*=i-2(H-D).\)
Thus when \(q_*<0\) it too is killed, as is
\(\psi_B^0(a N/A_A)\). We now treat \(q_*\ge0\), precisely
the range where the reciprocal trace correction can survive.

\proofstep{4}{Source correction from a second norm}\hypertarget{proofstep:4218751}{} 

For \(q_*\ge0\) one has \(i\ge 2(H-D)>2d>b_1\) and
\(2q_*\le4D-8H/3 < (4d-4j)/3 < b_1 .\)
A trace-one element in \(U/R\) can be chosen in grade
\(-b_R=-b_1\). Applying its weighted trace to \(c\)
gives \(c^\sharp\in R\) with
\(v_U(c^\sharp/c-1)\ge b_1\), because the nontrivial
automorphism of \(U/R\) acts on \(c\) through \(L/B\)
and its difference has relative \(U\)-grade at least \(2b_1\).
Then \(N_{R/B}c^\sharp/N\) has relative \(U\)-grade at least
\(2b_1\). Compare the two squares using the preceding bound
and \(v_U2\ge b_1\), and compare each norm with its square
using \(2i,2b_1\), respectively. Its relative \(B\)-grade
is therefore \(>q_*\).

We claim that the relative error satisfies
\begin{equation}\label{calc:151h}
\fitmath{.86\linewidth}{v_R\!\left(\frac{N_{U/R}\delta}{-a c^\sharp}-1\right)>q_*.}
\end{equation}
Compare both \(N_{U/R}\delta\) and \(N_{U/L}\delta\)
to \(\delta^2\). The relative \(U\)-gains are \(b_1,I\),
strictly larger than \(2q_*\). By \eqref{calc:151f},
\(N_{U/L}\delta\) agrees with
\(-\pi_L^{-b_1}D_{U/L} c\) to relative \(U\)-grade
at least \(I\), where \(D_{U/L}=-N_{U/L}d_{U/L}\).
The quadratic character of \(U/L\) is the pullback of
the character of \(R/B\). Its raw coefficient
\(\pi_L^{-b_1}D_{U/L}\) agrees to relative \(L\)-grade
at least \(I/2\) with \(a+\Delta_a\) by \eqref{calc:130b}--\eqref{calc:130c}.
Here \(v_L(\Delta_a/a)\ge i-b_1\), which gives
\(2(i-b_1)>2q_*\) in \(U\). Replacing \(c\) by
\(c^\sharp\) completes \eqref{calc:151h}.

Take the norm-phase representative \(d_R\) for \(R/B\)
as in \eqref{calc:130b}, and take \(a=-N_{R/B}d_R\) in \eqref{calc:151c}.
Then \(d_R^2/a\) agrees with one to relative grade \(i\)
by the trace ideal. Moreover
\(v_R(d_R c^\sharp x)=-i+2(H-D)=-q_*>-i/2 .\)
Thus \eqref{calc:151h} and the defining additive norm identity give
\begin{equation}\label{calc:151i}
\fitmath{.86\linewidth}{\begin{aligned}
 \psi_R(xN_{U/R}\delta)
 &=\psi_R(-d_R^2 c^\sharp x)
   =\psi_B^0\big(-N_{R/B}(d_R c^\sharp x)\big)\\
 &=\psi_B^0(a N/A_A).                                         
 \end{aligned}}
\end{equation}
The replacement of \(N_{R/B}c^\sharp\) is legitimate by its
strict relative precision above. This is the term from the
determinant in \eqref{calc:151c}, with the required sign.

\proofstep{5}{Odd tame descent of the signed comparison}\hypertarget{proofstep:4221085}{} 

Equations \eqref{calc:151g}--\eqref{calc:151i} give
\(\psi_B^0(N(P_A+a)/A_A)\).
We use \eqref{calc:151c} and \eqref{calc:151e} to obtain
\(\psi_B^0(\varpi^2 n_T P_N/A_N)\).
After undoing the scale this is
\begin{equation*}
\fitmath{.987\linewidth}{\psi_K\left(n_T\Tr_{D_N K/K}
                                       (z+\Delta)^{-1}\right).}
\end{equation*}
Deleting \(\Delta\) costs a term of \(B\)-grade at least
\(3k-j-6d+l/2>-j\), by the relative trace gain.
This is \eqref{calc:151d} raised to the odd degree \([K:F]\).
As in \eqref{calc:139a}, \cite{DeligneHenniart} in virtual dimension zero
against the higher source identifies the arithmetic relative
root over \(K\) with the same odd power of the ground one.
The relative roots have two-power order by determinant one
and the displayed additive formula. Odd-degree descent gives
the stated identity for \eqref{calc:151b}, and the two matched scalar references
restore the full signed factors.

\proofstep{6}{Smaller arithmetic different}\hypertarget{proofstep:4222082}{} 

Suppose \(w=2j+i<2d\). Retain the common tame odd-degree
field \(K/F\) and the scaled notation above. In particular the
arithmetic restriction is a genuine quartic character induction
from \(R/B/K\), whether or not that line exists over the
original block field. Let \(\beta_A\) be the raw coefficient
of its untranslated line on the true midpoint with respect to
the trace character from \(K\), so \(\varpi\beta_A=\rho_0\).
Write \(D_N/F\) for the genuine compact quartic. Put
\begin{equation*}
\fitmath{.987\linewidth}{z_A=\beta_A+q,\qquad z_N=\beta+q,\qquad
 A_i=\Tr(1/z_i),\qquad
 Z_i(X)=N(1+X/z_i) \quad(i=A,N).}
\end{equation*}
The traces and norms here are over \(K\) after tame extension.
The arithmetic line \(\nu\) on \(R\) includes the translating
scalar if present. We have
\begin{equation}\label{calc:151j}
\fitmath{.86\linewidth}{v_K(A_N-A_A)>3d .}
\end{equation}
Indeed apply the untranslated trace and norm estimates of \eqref{calc:151c}.
Shift both relative polynomials by the same scalar
\(\varpi q\), with no further displacement. This only compares
the two polynomials, without requiring a midpoint coefficient
at the shifted arguments. The trace difference has grade
at least \(-\max(H_0/2,i)\). The norm difference has grade at
least \(-2H+\min(H/2,H-i)\), exactly as in the calculation
there. Thus the reciprocal trace difference in normalized
coordinates has \(B\)-grade at least
\(\min(3H/2,2H-i)>2D\), using \(i<2d\) and \(H-D>d\).
Multiplying by \(\varpi\) and tracing to \(K\) proves \eqref{calc:151j}.

In this calculation \(A_i\) denotes a reciprocal trace, as
defined for this smaller-different case, and the relative norm notation in \eqref{calc:151c} is local to that calculation.
The last upper break of the arithmetic permutation action is at
most \((w+\max b_{ij})/4\le w/2<d\), by the largest-increment
tower argument of Proposition~\ref{calc:131}. The test quadratic \(H'/K\) is
therefore disjoint and \(E=RH'\) is totally ramified, with
wild different \(W=w+4d\) over \(K\),
relative quadratic break \(4d-w\) over \(R\), and wild
different \(w\) over \(H'\). The test inducing character
\(\xi\) has Swan \(2d\) and raw coefficient \(c_A\) of grade
\(-3d\) on \(H'\).

Here are the support estimates for \eqref{calc:103e}, using \(S=4k\).
The line \(\nu\) has coefficient \(z_A\) on grade \(\lceil2k\rceil\)
of \(R\). Indeed the original true midpoint suffices under tame
restriction, and for a translating scalar the trace reaches its
ordinary range while all nonlinear terms vanish. For the second
minor use the positive gain in \eqref{calc:135f}. The Swan is \(S-w\),
since \(S-w\ge\lceil2k\rceil\). Its pullback to \(E\) is
ordinary at \(z_A\) on grade \(S-w+1\), since the trace has
\(R\)-grade at least \(\lceil(S+4d-2w+1)/2\rceil\)
and the quadratic norm has grade \(>S-w\). This leaves
residual grade \(S-4d>4d\) over \(E\). The test is ordinary
at \(c_A\) there, since the trace to \(H'\) has grade
\(>d\) and all higher terms have grade \(>2d\).
Thus the common residual sums in the two Tate integrals
over \(E\) coincide after removing the endpoints.
The reference twist by \(\kappa_{H'/K}\) on \(R\)
is killed on its residual grade
\(\lfloor2k\rfloor+1-w>4d-w\). This is precisely the direct
shell calculation of \eqref{calc:103e}. With test trace and norm
\(p_i,n_i\), and \(U_i=1+p_i/z_i+n_i/z_i^2\), it gives
\begin{equation}\label{calc:151k}
\fitmath{.86\linewidth}{\frac{w_K((Y\chi)_K T_K)}{w_K((Y\chi)_K)^2}
 =\frac{\psi_K(4p_A)}
  {\nu(U_A)\,\Omega_K(Nz_A)\,\xi(Z_A(c_A))},}
\end{equation}
where \(\Omega=\det T\) for the untranslated core.

The central factor equals \(\Omega_K(Nz_N)\).
Indeed \(\Sw\Omega\le d\) in scaled units,
by the primitive determinant bound of \eqref{calc:140a}.
On the arithmetic field \(R\) the pullback of \(\Omega_K\)
is trivial on the same residual group as the quadratic
reference, since the trace gains \(w\) and all higher
minors have grade \(>4d\) by \(w<2d,\ k>2d\).
Consequently the arithmetic scalar twist ratio over \(K\)
is \(\Omega_K(N z_A)^{-1}\). It is the \([K:F]\)-th power
of the ground ratio by tame induction applied to \(\Omega-1\)
and the tame permutation minus its degree against the translated
source, since \(k>d\). In the ground compact presentation
the scalar formula preceding \eqref{calc:103e} gives \(\Omega(N_{D_N/F} z_N)^{-1}\), since
the unit at \(p_T/z_N\) is ordinary by \(k-d>k/2\),
and the norm increment is killed by \(\Omega\).
Equality follows from the matched scalar tests. Raising to the odd degree proves
the required central identity over \(K\).

In \eqref{calc:151k} the field value is
\(\nu(U_A)=\psi_K(4p_A+n_A A_A)\), by the two ordinary
bounds \(k-d>k/2,\ 2k-3d>k/2\). Its compact analogue in the
odd power of \eqref{calc:103d} is \(\psi_K(4p_N+n_N A_N)\).
By \eqref{calc:151j} one may use \(A_N\) in both.
Also
\(\xi(Z_A(c_A))=\xi(Z_N(c_A)).\)
The first coefficient difference at \(c_A\) has order
\(>3d/2\) by \eqref{calc:151j}, and every higher term has order
at least \(2k-3d>d\), hence is killed by \(\xi\).
We are left with exactly \eqref{calc:104b}--\eqref{calc:104c} at the common compact
polynomial \(Z_N\). The scalar calculation there cancels
\(\psi_K(A_N(n_N-n_A))\), using only \(k>2d\)
and the rank-two coefficient comparisons. For this use of Proposition~\ref{calcs:D1.52}, the estimate \eqref{calc:104b} holds on the
common tame field by the same trace-mean proof, with integral
odd scaled \(d\). The argument \(x_N\) in \eqref{calc:104c} is defined
over \(F\), and its congruence uses tame induction only in
dimension zero with scalar height \(<d\) in scaled units.
Thus every occurrence of cubing there is raising to
\([K:F]\). Odd-degree descent as in Proposition~\ref{calcs:D1.52} finishes this
branch and proves the assertion for enhanced blocks. The initial
reduction then gives the comparison for \(3s>8b\).
\end{proof}

\begin{proposition}[Comparison when the test supplies the larger depth]\label{calcs:D3.6}
For a source in the conjugate-distance family of Proposition~\ref{calcs:D2.10}, a ramified induced core of odd Swan conductor \(b\ge3j\) has the signed comparison if \(\max(s/4,b/2,h)>2j\). A primitive core has the comparison if \(3\max(s/4,h)>2b\). The first condition includes every \(b\ge4j+1\) without a further relation between \(s\) and \(j\).
\end{proposition}
\begin{proof}
Let \(h\) be the height of the translating scalar. For induction
from a ramified quadratic of break \(j\), put
\(t=\max(s/4,b/2,h)\). By Proposition~\ref{calcs:D3.2} we may
assume \(s/4<2j\).
We use \(K=\lfloor s/4\rfloor\) in Proposition~\ref{calc:131}, allowed here since
\(s/4<2j\le4e\). Put
\begin{equation*}
\fitmath{.987\linewidth}{f=K/4,\quad B=j/2>f,\quad A=w/4,\quad D_0=s/4 .}
\end{equation*}
If \(w\le K\), use the last paragraph of \eqref{calc:112a} with \(t>w,2j\)
for \(b\ge4j+1\), or the first paragraph after \eqref{calc:128a} for the
other cores since then \(k=\max(s/4,h)>2j\). Assume \(w>K\)
from now on. We have
\begin{equation}\label{calc:152b}
\fitmath{.86\linewidth}{t-D_0>B-f .}
\end{equation}
Indeed \(2j-K\) is a positive integer, \(D_0\le K+3/4\),
and \(t\ge2j+1/2\). Move the scalar as in \eqref{calc:148a}, so that
the largest height comes from the shifted test. Always use
the original true arithmetic source midpoint and its correction
from Proposition~\ref{calcs:D2.10}. In particular \(v d_1\ge-(A+f)/2\).

\proofstep{1}{Joint bounds for \(A>B\)}\hypertarget{proofstep:4229948}{} Assume \(A>B\). 

Run the joint calculation of \eqref{calc:148a} with the estimation parameter
\(B\) in place of \(f\). Only the joint bounds are changed.
In detail, \(C\le f<B,\ B<A\le2f,\ t>4B\), and the source
second minor has gain \(A-f>A-B\). Thus all of \eqref{calc:148b}--\eqref{calc:148h}
apply with this parameter, since the ordinary identities are on
the same true groups and the character of \(d_1\) on \(v y>-A/2\)
is unchanged. In evaluating the source phase we must reach
the original residual lattice of \eqref{calc:131e}. This follows from
\((t-A-B)/2+\ell\ge(D_0-A-f)/2\)
by \eqref{calc:152b}. The proof of \eqref{calc:126d} in \eqref{calc:148a} now applies.

In comparing the two supplementary phases the norm estimates use
only \(t>4B\) with the new parameter. There is one precision
in the cubic comparison which depends on \(D_0\). Keep the
original projection \eqref{calc:125c} to order \(A-f\). In the nontrivial
unequal-break case the comparison with the squared trace gains
at least \(A-B\) on terms originally of order \(t-D_0\).
The mixed square terms gain \(e\ge A-f\). Hence
\begin{equation}\label{calc:152c}
\fitmath{.86\linewidth}{2v(S-S')\ge\min(D_0+A-f,\ t+A-B)>A+3f .}
\end{equation}
This is exactly enough for the original \(d_1^3\). When the
traced term is killed, use \(S'=0\) and its order
\(\ge t-D_0+B\) in \eqref{calc:125c}. In those cases \(A-B\le B\),
so the same strict inequality holds. This proves \eqref{calc:148i}
with the original correction.

\proofstep{2}{Gaussian reduction for \(A\le B\)}\hypertarget{proofstep:4231456}{} Now assume \(A\le B\). 

We use the two groups of \eqref{calc:108c}--\eqref{calc:108d}, with larger normalized
different \(B\) and \(W=B+\ell'\), where \(0\le2\ell'\le A\).
Here \(t>4B\) and \(t>6\ell'\). The sole change in \eqref{calc:108e}
is that the source input is refined as in Proposition~\ref{calc:131}, including
its cubic. Its trace argument has order at least
\(t/2-A+\ell'>(D_0-A-f)/2\)
by \eqref{calc:152b} and \(A\le B\). The cubic vanishes there since
\(3(t/2-A)+A-D_0>t/2-2A>0\). This recovers the actual
pure Gaussian in \eqref{calc:108e}. The source norm supplement is trivial
by \(t>2A+2f\). In \eqref{calc:125c} the traced term has order at least
\(t-D_0+B\), by geometric expansion in the two factors and
the quadratic trace gain. Together with precision \(A-f\)
this gives \(2v S\ge\min(t+B,D_0+A-f)>A+3f\).
This also kills the cubic character on the required norm.
Thus \eqref{calc:148i} holds in this case as well.

In both cases for \(b<4j\) the dominant height is \(h>2j\).
We use the test refinement as in \eqref{calc:128a}. In the second
case the residual trace reaches test grade \(\lceil t\rceil-j\)
as required there. All remaining signed comparisons are precisely
the final step of \eqref{calc:148i}. This proves the first assertion.

For the second, restrict to the tame cubic of Proposition~\ref{calcs:D1.52}. Its ramification
index \(r_0\) gives \(b'=r_0b=3j\) and \(k'=r_0\max(s/4,h)>2j\).
The source still satisfies Proposition~\ref{calc:131a} with the original integer
multiplied by \(r_0\), and its true midpoint coefficient persists.
We just proved the arithmetic identity \eqref{calc:128a} at these heights,
including the case in which \(k'\) comes from the scalar.
Thus the argument after \eqref{calc:128b} and the descent in the proof
of Proposition~\ref{calcs:D3.2} apply without alteration.
\end{proof}

\begin{proposition}[Primitive tests in either scalar order]\label{calcs:D3.7}
For every source of odd minimum Swan conductor \(s>10e\) in
Proposition~\ref{calc:146h}, a primitive quadratic core of Swan
conductor \(b\), translated by a scalar of height \(h\), has the
signed comparison whenever
\begin{equation}\label{calc:153a}
\fitmath{.86\linewidth}{3\max(s/4,h)\ge2b.}
\end{equation}
In particular every primitive test is covered when \(s\ge16e-1\).
\end{proposition}
\begin{proof}
The last assertion follows from \(b\le6e-1\). Write \(b=3d\)
and put \(k=\max(s/4,h)\), so \(k\ge2d\).
By \eqref{calc:150a} we can suppose that the least increment \(a\)
satisfies \(4k+a<9d\), whence \(a<d\). The case \(s>8d\)
was proved in Proposition~\ref{calcs:D3.5}, and \(s=8d\) is impossible by oddness.
Thus the scalar dominates. We use the common tame odd-degree
field and scaled notation of Proposition~\ref{calcs:D3.5}. For the proof here put
\(j=a\) also in the equal-increment case. In particular \(j\)
is integral in the scaled units. We explain first the choice
of fields for Proposition~\ref{calcs:D3.5}, and then check the boundary \(k=2d\).

\proofstep{1}{The extra source presentations}\hypertarget{proofstep:4234627}{} 

For a strict pair with \(s\le6j\) in the original scale,
use \eqref{calc:141b}. Perform the arithmetic calculation of Proposition~\ref{calcs:D3.5}
using the compact relative coefficient \(\beta\) exactly
as in \eqref{calc:151c}. It is the genuine relative rank-two coefficient
after normalization. No use of \(s>6j\) occurs in the proof of
\eqref{calc:151c}. The relative arithmetic break \(i\) is greater than
\(j\), by \eqref{calc:140b} and the least-break argument there. Thus
\(w=2j+i>3j>2d\), since \(s>10e>5d\) and \(s\le6j\).
The shifted compact quartic has wild different
\(>3j>2d\) too. This last lower bound is all that \eqref{calc:151d}
uses about that different. We use \(\alpha+q\) there in place
of \(\beta+q\). The change in comparing the two final
reciprocal traces has raw \(P\)-grade after multiplication
by \(n_T\) at least
\begin{equation*}
\fitmath{.86\linewidth}{4k-2j-6d\ge2d-2j>0}
\end{equation*}
by the exact quotient in \eqref{calc:147a}. Thus the calculation gives
the required phase also for this presentation.

For equal increments work on the common tame field with the
quadratic flag of \eqref{calc:140e}, including the normal closure in the
finite quotient before taking a Sylow subgroup. The four
permutation letters still form a transitive orbit of the
wild four-group, and a 2-group acting on
three pairings fixes at least one. Both quadratic steps have
break \(j\) in the scaled units. Take \(B\) to be this first
quadratic over the tame field and \(R\) the arithmetic quartic,
so \(i=j,\ w=3j\). Choose any normalizer \(\varpi\) of
\(B\)-grade \(j\) as in Proposition~\ref{calcs:D3.5}, using the normalized character
\(\psi_K\Tr_{B/K}(\varpi^{-1}\cdot)\).
The original arithmetic coefficient remains valid on the true
midpoint by tame trace. The test and its three choices of
inducing field behave exactly as in Proposition~\ref{calcs:D3.5} since \(j<d\).

Here we need no compact block over \(B\). We use the relative
trace and norm of the unchanged arithmetic coefficient in the
role of both untranslated polynomials in \eqref{calc:151c}, with
\(\rho_0=\varpi\beta\). Shift the comparison polynomial by
\(Q=\varpi(q+\Delta)\) and the arithmetic coefficient by
\(Q+\Delta_R\) as in \eqref{calc:151c}. The missing untranslated trace
term of grade \(-i\) is harmless in the translated calculation,
since \(i=j<H/2\) by \(H=2k-j\) and \(j<d\). In detail,
the translated difference of traces is
\(-\Tr_{R/B}\Delta_R\) of grade at least
\(-H/2\), and the norm change is the sum of the trace
of \((\bar\rho_0+Q)\Delta_R\) and \(N\Delta_R\), of grades
at least \(-3H/2,-H-i\). These give \eqref{calc:151c} at the translated
height, with its quadratic character coefficient included.
The trace ideal gives the required bound with \(l=i=j\)
for the substitution of \(\Delta\) at the end.

For \(w>2d\) the compact calculation \eqref{calc:151d} uses the compact coefficient and the arithmetic calculation uses
\(\beta\). In the case of \eqref{calc:144h} compare the final reciprocal
traces by the derivative bounds at the end of \eqref{calc:147a}, now
with \(u=k-3d/2\ge d/2,\ a=j<d\). All three bounds are
strictly positive. Otherwise the coefficients already agree.
If \(w<2d\), then \(3a<2d\) before scaling and
\(s>10e>5d\) implies \(s>6a+1\) since \(d\ge1\).
Thus the field and coefficient are unchanged as in Proposition~\ref{calc:131}.
For \eqref{calc:151j} the two quartic reciprocal traces are identical.
All the remaining low-different calculations use only the
arithmetic tower, the compact field, the two ground
scalar factors and this comparison of reciprocal traces.
This proves the asserted extensions for \(k>2d\).

\proofstep{2}{The scalar boundary}\hypertarget{proofstep:4238352}{} 

Equality forces a dominating scalar and integral odd \(d\).
If \(j\ge d\) use \eqref{calc:139a} or \eqref{calc:150a}, so \(j<d\).
We use scaled notation as in Proposition~\ref{calcs:D3.5}. Equality \(w=2d\) is impossible.
It would give a positive even quadratic break \(i=2(d-j)<4e\)
over \(B\), whereas the only possible even break there is \(4e\).

The ground compact label and, in the low-different calculation,
the arithmetic line are ordinary at the shifted coefficient even at
order \(k/2=d\). Indeed \(s/8<d\), so this is above the
original ordinary threshold. For a displaced compact coefficient
the grade \(4d\) also exceeds \(2j\) and \((s-3j)/2\). For the scalar norm pullback the trace has order
strictly above \(d\), the second minor strictly above \(2d\)
and the higher minors above \(2d\). For the strict second-minor
gain one may simply form the norm along the quadratic tower.
The sum of the inner quadratic norms acquires the outer trace
gain, and the norm of the inner trace acquires the inner gain.

If \(w>2d\), the reciprocal estimate in \eqref{calc:151c} is strict since
\(3H/2-2D=j/2\). In \eqref{calc:151d} the first unit is now covered by
the preceding ordinary law. Replacing its denominator costs order zero
before the positive quartic trace gain. The four test increments
still reach order \(>3d/4\). For the second and third terms the
strict gains in the second and third quartic minors kill the
possible zero-order exponents. In \eqref{calc:151e} the two error products
have grades at least \(i/2,w/2-d/2\), both positive.
The high scalar inequality remains strict in \eqref{calc:151g} since
\(8k-18d+w=w-2d>0\). We use \(2(H-D)=2d>b_R/2\), since \(b_R/2\le b_1<2d\), together with
\(2H-3D+b_1/2=j/2\) and
\(2q_*\le(4d-4j)/3<b_1\).
If \(q_*\ge0\), then \(i\ge2d>b_1\) and
\(i-b_1>q_*\). These give all strict precisions of \eqref{calc:151h}--\eqref{calc:151i}.
In the final substitution \(3k-j-6d+l/2=-j+l/2>-j\).

If \(w<2d\), \eqref{calc:151j} is still strict since \(2(H-D)=2d>i\).
The residual grade on \(E\) is now \(4d\). The trace to \(H'\)
has grade \(>d\) and the second minor has grade \(>2d\)
by the positive gain just proved, applied to the base-changed
ramified quadratic tower over \(H'\). Thus \eqref{calc:151k} holds.
The quadratic reference and the central argument are unchanged,
since the residual grade on \(R\) is \(4d+1-w>4d-w\).
In the equality of the two values of \(\xi\), the terms of
degree at least two have order \(>d\), again from the second
minor. The two field values use the ordinary law above at order
\(d\).

For clarity, here are the boundary precisions in \eqref{calc:104c} with the
common quartic polynomial \(Z_N\) of \eqref{calc:151k}. Put
\(A=\Tr(1/z_N)\). For \(i=A,N\) write
\(Z_N(c_i)=\ell_i-n_i r_i/c_i\), so \(r_i\) denotes the
reduced coefficient called \(z_i\) in \eqref{calc:103g}.
Then
\begin{equation*}
\fitmath{.987\linewidth}{v_K A>2d,\quad v_K(\ell_i-1)>d,\quad v_K(r_i-A)>3d,\quad
 v_K\big(Z_N(c_i)-1\big)>d/2 ,}
\end{equation*}
where the last valuation is extended to the quadratic field.
Indeed the coefficients of \(Z_N\) of degrees one through three
have orders strictly above \(2d,4d,6d\), respectively, and the
last has order \(8d\). Reduce by \(c_i=p_i-n_i/c_i\) using
\(v_Kp_i\ge-d,\ v_Kn_i=-3d\).
Consequently \(x=-n_N r_N/\ell_N\) has order \(>-d\), as
needed for the arithmetic scalar twist in \eqref{calc:104c}, and
\(\kappa(\ell_N)=1\). Put \(\Delta n=n_N-n_A,\ \Delta p=p_N-p_A\),
\(d_0=\ell_N-\ell_A\) and \(d_1=n_N r_N-n_A r_A\).
Then \(v_K d_0>d\) and \(v_K d_1>-d/4\), since
\(v_K(d_1-A\Delta n)>0\) and \(v_K\Delta n>-9d/4\)
by \eqref{calc:104b}. In the first factor of \eqref{calc:104c}
the denominator may be dropped since \(c_A d_0-d_1\)
has order \(>-d/2\). Its trace \(p_A d_0-2d_1\) has positive
order. In the second factor the increment has order \(>3d/4\),
and \((xp_N+x^2)/n_N\) has order \(>d\).
The product \(x^2\Delta p/n_N\) has strictly positive order.
Since \(v_K(x/n_N+A)>3d\), the answer is
\(\psi_K(A\Delta n)\) of order at most two as required, since the normalized absolute ramification index exceeds \(d/2\).
This proves \eqref{calc:153a} including both orders of the different.
\end{proof}

\subsection{The differential comparison at greater depth}

\begin{lemma}[A conditional comparison of two quadratic fields]\label{calcs:D3.8}
Let the arithmetic quadratic field have break \(j\), let the core have odd Swan conductor \(3j\le b<4j\), and put \(t=b/2\). Suppose \(k>3j/2\) and \(k\ne t\). Assume the arithmetic endpoint formula \eqref{calc:154a}, the coefficient bounds \eqref{calc:139c}, and the ordinary value of the source label at the comparison unit specified in \eqref{calc:154b}. If
\[
 w/4>2j-k-4(t-k)_+,
\]
then the compact expression equals that arithmetic endpoint. The endpoint formula and the single-unit ordinary value are hypotheses of this comparison.
\end{lemma}
\begin{proof}
Take a ramified quadratic arithmetic test field \(H/F\) of break
\(j\), an odd core induced from \(\xi\) of Swan \(b-j\) over \(H\),
and the ordering and reference conventions of \eqref{calc:149c}--\eqref{calc:149d}, now
with \(H\) in place of \(P\) and the quartic source field \(D\)
independent of \(H\). Put \(\delta=|k-t|>0\).
We use \(z=\beta\) or a dominating scalar shift \(z=\beta+q\) of
height \(h=k>t\). Take the coefficient bounds \eqref{calc:139c}, where
\(a>0\) is the minimum quartic increment and \(w\ge3a\).
Assume the following arithmetic endpoint, using the references of \eqref{calc:149d}.
\begin{equation}\label{calc:154a}
\fitmath{.86\linewidth}{\frac{L_A R_{x_A}}
 {\Gamma(F_A)\xi(G Z(c))\kappa(G\ell_A)}.}
\end{equation}
This is \eqref{calc:128a} substituted into \eqref{calc:105e} below. Above, \eqref{calc:154a}
is a separate hypothesis with the common fourth power divided
out. In both cases \(R_x\) denotes the quotient \eqref{calc:105f},
with a scalar ordinary at \(x\). No finite Gaussian expression
for this quotient is assumed.

In this notation the two remaining hypotheses are
\begin{equation}\label{calc:154b}
\fitmath{.86\linewidth}{\begin{aligned}
   w/4&>H_*,\qquad H_*=2j-k-4(t-k)_+,\\
   \Gamma(1+W)&=\psi_D(zW),\qquad
              W=\alpha z/(z^2+p z+n),
 \end{aligned}}
\end{equation}
where \(p=\Tr c,\ n=Nc\), and \(\alpha\) is as in \eqref{calc:149b}.
In particular only one actual quartic unit is needed.

\proofstep{1}{Test differential with trace gain at least \(j/2\)}\hypertarget{proofstep:4244603}{} Assume the quartic trace gain is at least \(j/2\).
We first isolate the test calculation used in
Lemma~\ref{calcs:D5.19} and Propositions~\ref{calcs:D5.20}
and~\ref{calcs:D5.21}. It remains valid for \(k<t,\ k\le3j/2\).
Write \(B=j/2,\ r=t-j\ge B,\ \delta=|t-k|>0\) and
\(v=\min(a/2,B)\). We use \(p_N=p+\alpha\) if \(b<4j\) and the common coefficient, with \(\alpha=0\) in this calculation, if \(b>4j\). For \(G,Z,\ell_i,x_i\) in \eqref{calc:149c} one has, independently of the action of the source label on \(1+W\),
\begin{equation*}
\fitmath{.987\linewidth}{\frac{\lambda_N(GZ(c_N))}{\xi(G Z(c))\kappa(G\ell_A)}
 =
 \psi_F\!\left(4\alpha\,{\bf1}_{k>t}
              -\Tr_{D/F}\frac{\alpha z^2}{z^2+pz+n}\right).}
\end{equation*}
Here \(D,z\) describe the source polynomial being tested. In particular keep the ground factor \(\kappa(G)\) when the compact polynomial has been displaced. This formula alone does not remove the contribution of \(1+W\) on the source.

Indeed \eqref{calc:154c} gives \(v_F(x_i/c)\ge\delta+B\), using the trace gain \(B\) on the odd coefficients, also on the inverse by the third minor. For the constant variation use \(r+\delta+B\) at \(k>t\) and \(r+3\delta+B\) at \(k<t\), both \(>j\). Both positive scalar heights are \(<t-B=(b-j)/2\).
Thus step~\hyperlink{proofstep:4187376}{(2)} of
Proposition~\ref{calcs:D3.3} makes both residual Tate ratios
and the scalar endpoint quotient in \eqref{calc:105l} equal to one. For \(b<4j\), the \(\xi\)-increment has order at least \(\min(v_F\Delta\ell,r+2\delta+v)>(b-j)/4\), using \(t\ge3j/2,\ v\ge0\) in \eqref{calc:154c}. The nonlinear terms after varying the scaled trace have order at least \(2r+\delta>t-B\). Hence after multiplication by \(c\) only the first differential contributes. This uses the polynomial remainders in the basis \(1,c^{-1}\), with no precision loss from differentiating an individual root.

For detail, in the dual numbers at fixed norm write \(\dot p=\alpha,\ \dot c=\alpha c/(c-\bar c)\). Differentiate \(Z(c)=\ell(1+x/c)\), subtracting the variation of \(c\) on the right because the transferred argument is evaluated at fixed \(c\). The exponent under trace is
\begin{equation*}
\fitmath{.987\linewidth}{\dot c\left(c Z'(c)/Z(c)+x/(c+x)\right).}
\end{equation*}
The second summand traces to \(\alpha x^2/(x^2+px+n)\), of order at least \(2\delta>0\). For each conjugate \(z_m\) use
\(\sum_{c,\bar c}\dot c\,z_m/(z_m+c)=\alpha z_m^2/(z_m^2+pz_m+n)\).
The logarithmic derivative contributes the negative of this term, plus \(\alpha\) if \(k>t\). This proves the formula. With the common coefficient the two scalar ratios and the central action give it directly.

\proofstep{2}{Both scalar comparisons at the test}\hypertarget{proofstep:4247201}{} 

Choose \eqref{calc:149b} and the same scaled valuation basis as in \eqref{calc:149e}.
The scaling element of order \(t\) is taken in an algebraic
closure. The Taylor terms descend after undoing this scaling,
as in \eqref{calc:149f}, also in the cubic calculation below.
Put
\begin{equation*}
\fitmath{.987\linewidth}{r=t-j\ge j/2,\quad u=\min(w/4,j/2),\quad v=\min(a/2,j/2).}
\end{equation*}
We have \(u\ge v\), \(r+3\delta+u>j\), and below also
\(r+\delta+u>j\). Indeed \(k>3j/2\) and \eqref{calc:154b} give both
inequalities, recalling \(k=t+\delta\) below, \(k=t-\delta\) above.
For both polynomials of \eqref{calc:149c}, use the notation \(\mathcal L,\mathcal M\)
of \eqref{calc:149e} and replace the first and third gains there by \(u\)
and the second by \(v\). Their reductions satisfy
\begin{equation}\label{calc:154c}
\fitmath{.86\linewidth}{\begin{aligned}\begin{aligned}
 v_F(\Delta\ell)&\ge
 \begin{cases}
 r+\delta+u&\text{below},\\
 r+3\delta+u&\text{above},
 \end{cases}\\
 v_F(x_i/c)&\ge\delta+u,\qquad
 v_F((x_N-x_A)/c)\ge r+2\delta+v .                             
 \end{aligned}\end{aligned}}
\end{equation}
To see this let \(Y=\lambda c_i\) be the scaled unit variable,
\(P_i=\lambda p_i\) of order \(\ge j/2\), and \(N=\lambda^2n\)
a unit. The constant and inverse coefficients of \(Y\) are
\(P_i,-N\), those of \(Y^2\) are \(P_i^2-N,-NP_i\).
For \(Y^{-1},Y^{-2}\) the constant coefficients are \(0,-1/N\)
and the inverse coefficients \(1,P_i/N\). Thus for the constant
variation above the first two degrees contribute zero. In either
orientation the third-degree coefficients are integral polynomials,
and every change of a fourth-degree coefficient costs at least
\(r+j/2\) before its factor of order \(4\delta\), as in \eqref{calc:149f}.
For the fourth-degree inverse coefficient at the base point use
its divisibility by \(P_i\). These estimates give the stated bound
on \(\Delta\ell\), \(v_F\mathcal M(P_i)\ge\delta+u\) and
\(v_F\Delta\mathcal M\ge r+2\delta+v\). Division by \(\ell_i\)
preserves this last bound since \(2u\ge v\).

Write \(m=b-j\), \(h_*\) for the maximum height of the two
scalar arguments \(x_i\), and \(d_*\) for the height of their
difference. Heights at integral arguments are zero. Then
\begin{equation}\label{calc:154d}
\fitmath{.86\linewidth}{h_*\le\max(0,t-\delta-u),\quad
 d_*\le\max(0,j-2\delta-v),\qquad
 d_*<I:=\min(\lceil m/2\rceil,m-h_*).}
\end{equation}
Indeed \(d_*<j\le m/2\) and when both upper bounds are positive
the surplus \(m-h_*-d_*\) is at least
\(r+3\delta+u+v-j>0\).

Fix the scalar at \(x_A\) used in \eqref{calc:154a}. There is a choice at
\(x_N\) with
\begin{equation}\label{calc:154e}
\fitmath{.86\linewidth}{R_{x_N}=R_{x_A}.}
\end{equation}
Put \(J=m+1-I\). On \(H\)-grade \(J\) each product character
\(\xi(\eta_{x_i}\circ N_{H/F})\) is ordinary at \(c+x_i\).
Indeed \(J>m/2,\ J>h_*\), and the scalar trace term has order
\(\ge(J+j)/2>h_*/2\). The increments \(x_i/c\) are positive,
so the Swans remain \(m\). In the normalized Tate expressions,
translation at grade \(J\) restricts both integrals to the same
residual shell of grade \(I=m+1-J\). Their phases there are
\begin{equation*}
\fitmath{.987\linewidth}{\frac{\psi_H((c+x_i)y)}
 {\xi(1+y)\eta_{x_i}(N(1+y))}\qquad(v_Hy\ge I).}
\end{equation*}
If \(d_*<h_*\) the two heights equal \(h_*\) and one can take
\(\eta_{x_N}=\eta_{x_A}\eta_{x_N-x_A}\), ordinary at \(x_N\).
The phases agree by \(I>d_*\): the norm term has grade \(>d_*\)
and the trace term is ordinary for the difference scalar. If
\(d_*=h_*\), the same argument compares each phase to the
unshifted one. This proves \eqref{calc:154e}, including integral arguments.

\proofstep{3}{Scalar and test differential}\hypertarget{proofstep:4250927}{} 

The scalar comparison at \(x_N\) now gives \eqref{calc:105l}, since
\(h_*<t\). The central factor at \(G\) cancels by
\(\lambda_N|_F=\kappa\xi|_F\). Also \(\kappa(\ell_N/\ell_A)=1\)
by \eqref{calc:154c}. The \(\xi\)-increment has order
\(\ge\min(v_F\Delta\ell,r+2\delta+v)>(b-j)/4\) since
\(t\ge3j/2\). The scalar increment has order at least
\(r+\delta+u>h_*/2\), using \(r+3\delta+3u>j\). Thus both
are ordinary. As in \eqref{calc:149f}, the higher terms in the two scaled
coefficient differences have order at least
\(2r+\delta>t-j/2\), so the \(\xi\)-exponent is \eqref{calc:149g}.

The exact ground scalar exponent is
\(-\alpha x_N^2/(n+p_N x_N+x_N^2)\). Replacing its numerator
by \(-\alpha x_A^2\) costs order at least
\(r+3\delta+v+u-j>0\) after division. The relative change of
denominator in replacing \((p_N,x_N)\) by \((p,x_A)\)
has order at least \(r+\delta+u\), by \eqref{calc:154c} and
\(v_F(p_i/c)\ge j/2\). Its effect costs order at least
\(r+3\delta+3u-j>0\). This cancels exactly the second term
of \eqref{calc:149g}. We use \eqref{calc:154b} for \eqref{calc:149h}. The same differential identity
gives the claimed equality in both depth orders.

\proofstep{4}{Automatic source condition}\hypertarget{proofstep:4252129}{} 

The order of \(W\) is
\begin{equation}\label{calc:154f}
\fitmath{.86\linewidth}{\omega=k-j+2(t-k)_+ ,\qquad
                  2\omega-k=-H_* .}
\end{equation}
An enhanced source at grade \((s+1)/2-a\) therefore suffices
when \(a/2>H_*\), with a scalar pullback ordinary there by
\eqref{calc:139c}. This hypothesis also gives the first line of \eqref{calc:154b}.

For an equal-increment source, \(a=w/3<2e,\ s>12e\), at its
true arithmetic coefficient as in \eqref{calc:139d}, the first line of \eqref{calc:154b}
alone suffices when there is no dominating scalar. Indeed
\(4\omega>4e\) and its integer value exceeds \(2a+1\) and
\(2\), so the correction vanishes on this unit. Also
\(2\omega>k-w/4\), the true midpoint bound. Here the true arithmetic coefficient is chosen first, ordinary on
\(J_s=\lfloor(s-w)/2\rfloor+1\). In the low-different range
it is a permitted input of \eqref{calc:112a} since \(J_s\le(s+1)/2\).
The assertion makes no claim for an arbitrary coefficient known
only at the later compact ordinary grade.

For a dominating scalar \(k=h\), the same conclusion holds
provided also
\begin{equation}\label{calc:154g}
\fitmath{.86\linewidth}{a/2+2(k-s/4)>2j-k.}
\end{equation}
Indeed \(W=W(q)(1+y)\) with \(W(q)\) defined by replacing \(z\)
by \(q\), and \(v_Fy\ge k-s/4>0\). The second coefficient of
\(1+y\) is \(6+3\Tr y+e_2(y)\), of order greater
than \(2j-k\) by \(e\ge j/2\), \eqref{calc:154b}, \eqref{calc:139c} and \eqref{calc:154g}.
This kills the second norm term at \(W\). The trace term has
order \(\ge\omega+w/4>j\ge k/2\) if \(k\le2j\), and otherwise
already \(\omega>k/2\). The third and fourth terms are killed
by \(3(k-j)>k\). Thus the scalar pullback gives the prescribed
ordinary value.
\end{proof}

\begin{lemma}[The conditional differential after tame cubic extension]\label{calcs:D3.9}
Assume the arithmetic endpoint formula \eqref{calc:128a} over the prescribed odd tame cubic extension, with the genuine quartic arithmetic line and its compact inverse. In the scaled valuation put \(b=3j\), \(\delta=k-3j/2>0\), \(u=\min(w/4,j/2)\), and \(v=\min(a/2,j/2)\). If
\[
 u>j/2-\delta,\qquad 2\delta+v>j/4,
\]
and the source label is ordinary at the comparison unit of \eqref{calc:154h}, then the signed comparison holds. The source labels agree by cubing on embedded units.
\end{lemma}
\begin{proof}
Let \(K\) be the odd tame cubic of Proposition~\ref{calcs:D1.52}. We use the true
arithmetic ordinary coefficient \(\beta\) on both sides. Multiply
all breaks and heights by \(e(K/F)\) and use the valuation of
\(K\). For the restricted primitive core, put \(t=3j/2\) as in
\eqref{calc:154c}. The hypotheses on the bounds and the comparison
unit take the form
\begin{equation}\label{calc:154h}
\fitmath{.86\linewidth}{u>j/2-\delta,\qquad 2\delta+v>j/4,\qquad
 \Gamma_K(1+W)=\psi_{DK}(zW),\qquad
 W=\frac{z\Delta p+\Delta n}{z^2+p_A z+n_A}.}
\end{equation}
Here \(\Gamma_K\) denotes the translated compact label belonging
to the arithmetic input over \(K\) and, as in Proposition~\ref{calcs:D1.52}, \(p_N,n_N\)
come from the genuine ground compact test. The second bound is
automatic for an equal-increment field when the first holds,
since then \(v\ge2u/3\).

For the use of \eqref{calc:128b} one needs equality of the two source
labels only on embedded units, namely
\begin{equation}\label{calc:154i}
\fitmath{.86\linewidth}{\Gamma_K(x)=\Gamma(x)^3\quad(x\in\OO_D^\times).}
\end{equation}
We recall the proof to avoid requiring either label ordinary
at the individual unit \(U_N\). This applies with the same
coefficient for the two scalar constructions, as in Proposition~\ref{calc:131a}.
The true ordinary arithmetic law survives odd tame pullback,
since the tame trace reaches the original midpoint and the
higher terms of the norm are killed there. For a ground scalar
of positive height lower than \(s/4\) in the original normalization,
consider the standard quartic root after twisting divided by its
untwisted value. For one of greater height take the twisted root
divided by the fourth power of the scalar root. In each case
the analogous ratio over \(K\) is the cube by tame induction in
virtual dimension zero and \cite[4.9]{DeligneHenniart}. Indeed pair
the tame permutation minus three and the scalar minus one
against the quartic in the first case, and that permutation
minus three and the quartic minus four against the scalar in
the second. The original linearizer remains ordinary over \(K\).
Inserting the two compact scalar endpoints gives \eqref{calc:154i} before
translation on all units \(1+c/\beta\) below and \(1+\beta/c\)
above, for ground coefficients \(c\) of the stated positive
heights. Ground units use the central characters, by restriction
of the determinant and the norm. The two labels kill the embedded
\(U_D^{s_{\rm old}}\), by their ordinary laws. Every odd grade
below \(s_{\rm old}\) occurs on the two indicated lines, and every
grade \(2\bmod4\) by \eqref{calc:107q} with grades one and one less than
the target. Terms beyond the cutoff are already killed. Thus
the equalities generate all units. The translated norm characters
satisfy \eqref{calc:154i} by transitivity. This proves \eqref{calc:154i} without
identifying the label over \(K\) with a compact base change.

As in \eqref{calc:128b}, divide by the square of the translated source
standard root. The embedded unit in the cubed compact expression
then uses \eqref{calc:154i}, the central restriction uses the determinant,
and the arithmetic expression uses \eqref{calc:128a}. Thus we have \eqref{calc:105k}
over \(K\) with the compact test endpoint cubed. We will use the ground scalar comparison in the proof of
\eqref{calc:104c}, retaining the two central factors until we
have compared their arguments.
We now check the entire differential, including the nonconstant
norm of the test.

By \eqref{calc:104b}, after scaling \(Y_i=\lambda c_i\) with
\(v_K\lambda=t\), the traces \(P_i=\lambda p_i\) have orders
at least \(r=j/2\). The \(N_i=\lambda^2 n_i\) are units and
\(q_0=v_K\Delta N>3j/4\).
For the two coefficients \(\ell_i,\mathcal M_i=\lambda\ell_i x_i\)
of the reduced polynomial in \eqref{calc:149e}, use
\begin{equation*}
\fitmath{.987\linewidth}{\begin{aligned}
 \ell_i={}&1+P_iD_1+(P_i^2-N_i)D_2
       +(P_i^3-2P_iN_i)D_3+(P_i^4-3P_i^2N_i+N_i^2)D_4,\\
 \mathcal M_i={}&-N_i[D_1+P_iD_2+(P_i^2-N_i)D_3
                           +(P_i^3-2P_iN_i)D_4],
 \end{aligned}}
\end{equation*}
with \(D_m\) now the coefficients of \(Y^m\) in \(Z(Y/\lambda)\),
of orders \(\ge m\delta+(u,v,u,0)_m\).
At fixed \(N_i\) the bounds are \eqref{calc:154c}, also for trace changes
of order \(\ge r\). Changing just \(N_i\) changes \(\ell_i\)
by order \(>j\) since the second coefficient costs
\(q_0+2\delta+v>j\) and at the fourth one the derivative
in \(N_i\) gains \(j/2\) and \(2q_0>j\).
The inverse coefficient costs at least \(q_0+\delta+u\) under
this change. Consequently
\begin{equation}\label{calc:154j}
\fitmath{.86\linewidth}{v_K\Delta\ell>j,\quad v_K(x_i/c)\ge\delta+u>j/2,\quad
 v_K((x_N-x_A)/c)\ge L=\min(r+2\delta+v,q_0+\delta+u).}
\end{equation}
Both scalar heights are \(<j\), so \(R_{x_i}=1\) as in \eqref{calc:154d}--\eqref{calc:154e}.
The norm polynomial has ground coefficients, so \(x_N,\ell_N\)
are ground elements. Put \(c=c_A\) and choose a ground scalar
ordinary at \(x_N\), with pullback \(\eta_K\). Its scaled height
is \(<j<t\), so the scalar quotient over \(K\) is the cube
of the ground quotient by the tame induction argument in the
proof of \eqref{calc:104c}. Write \(\kappa\) for the character
of the inducing quadratic over \(K\). At \(\ell_N\) the central
restriction gives
\(\lambda_N(\ell_N)^3=\kappa(\ell_N)\xi(\ell_N)\).
Thus with \(E_A\) as in \eqref{calc:128b} we obtain
\[
 \frac{\lambda_N(Z(c_N))^3}{E_A}
 =\kappa(\ell_N/\ell_A)
   \,\xi\left(\frac{\ell_N(1+x_N/c)}{Z(c)}\right)
   \eta_K\left(\frac{n_A+p_Ax_N+x_N^2}{n_N+p_Nx_N+x_N^2}\right).
\]
The first factor is one by \(v_K(\ell_N-\ell_A)>j\), since
both arguments are units. We need only this relative precision.
The \(\xi\)-increment is ordinary since \(L>j/2=(b-j)/4\). The nonlinear terms in its scaled
numerator have order \(\ge2r+\delta>t-j/2\), so are killed
after tracing. Its remaining exponent is \eqref{calc:149g} with
\(\epsilon=(c\Delta p-\Delta n)/(c-\bar c)\).

The scalar increment in \eqref{calc:105l} has order at least
\(\min(q_0,r+\delta+u)>j/2\), hence is ordinary. In its exponent
\begin{equation*}
\fitmath{.987\linewidth}{-\frac{x_N(\Delta n+x_N\Delta p)}
               {n_N+p_N x_N+x_N^2}}
\end{equation*}
replacing \(x_N\) by \(x_A\) in the first numerator term costs
order \(\ge L-t+q_0>0\), by \(q_0+2\delta+v>j\) and
\(2q_0>t\). For the second it costs
\(\ge L+\delta+u-j>0\). The denominator changes relatively
by order \(\ge\min(q_0,r+\delta+u)\). This change is killed,
since the two terms after division have orders at least
\(-t+\delta+u+q_0\) and \(-j+2\delta+2u\), respectively.
For a fixed argument \(y\) the two roots give
\[
 \frac{\epsilon y}{c+y}+\frac{\bar\epsilon y}{\bar c+y}
       =\frac{y(\Delta n+y\Delta p)}{n_A+p_Ay+y^2}.
\]
Taking \(y=x_A\) cancels the scalar exponent against the second
summand of \eqref{calc:149g}. Taking \(y\) successively equal to
the four conjugates of \(z\) combines the first summand with
\eqref{calc:154h} to give \(4\Delta p\).
The odd-power descent in \eqref{calc:128b} proves the ground assertion.

For the equal-increment field at \(s>12e\) the last condition in
\eqref{calc:154h} follows under the same scalar proviso \eqref{calc:154g} as in \eqref{calc:154f}.
Indeed the \(\Delta p\) part has order at least \(k-j\)
and the \(\Delta n\) part has order \(\ge q_0+2\delta>k/2\).
The latter therefore contributes only the ordinary linear term
for the compact and scalar laws. In the former use \eqref{calc:154f}--\eqref{calc:154g}
with \(\Delta p\) in place of \(\alpha\).
More explicitly write \(W=W_p+W_n\) according to these two
terms and factor through \(1+W_p\). In the ordinary exponent
for \(W_n/(1+W_p)\) the error after replacing it by \(W_n\)
has traced order \(\ge q_0+2\delta-j+w/4>0\) by \eqref{calc:154h}.
\end{proof}

\begin{proposition}[A deeper quadratic break for a small-different source]\label{calcs:D3.10}
Let the source be a quartic character induction with odd \(s>4w\),
true arithmetic coefficient and least conjugate increment \(a\).
For a ramified quadratic core of odd Swan conductor \(3j\le b<4j\),
put \(t=b/2\), \(k=\max(s/4,h)\), \(M=\max(k,t)\), \(A=w/4\)
and \(H_*=2j-k-4(t-k)_+\). Assume that the scalar is absent
(\(q=0\)) or dominates both inputs. The arithmetic endpoint
formula \eqref{calc:154a} holds in either depth order if
\begin{equation}\label{calc:155a}
\fitmath{.86\linewidth}{3j/2<k\le2j,\qquad M+A>2j,\qquad
            a/2>2j-k\quad\text{if }q\ne0.}
\end{equation}
The full signed comparison follows if also
\begin{equation}\label{calc:155b}
\fitmath{.86\linewidth}{w-a<k-H_*.}
\end{equation}
\end{proposition}
\begin{proof}
In \eqref{calc:112a} choose the true arithmetic ordinary coefficient
\(\beta\) at \(J_s=\lfloor(s-w)/2\rfloor+1\) after moving any
lower scalar to the source. We have \(w\ge3a\). As in
\eqref{calc:139c}, the second coefficient has gain \(a/2\) and the
first and third have gain \(A\) in ground order. Take a ramified
quadratic arithmetic test field \(H/F\) of break \(j\) and use
\eqref{calc:149c}, with \(p,n\) the trace and norm of its true
coefficient. Set \(B=j/2\). As in \eqref{calc:149a}, either \(q=0\)
or \(h=k>\max(t,s/4)\).
The bound \eqref{calc:155b} is automatic for equal increments and when
the scalar is dominant. Indeed \(w<k\) and \(H_*\le2j-M<A\). For equal increments
\(a=w/3>A\), and for a dominating scalar
\(H_*=2j-k<a/2\). In either case \(w-a<k-H_*\).
The proof uses the arithmetic line of \eqref{calc:112a} and keeps
the genuine compact test field.

\proofstep{1}{The ramification change}\hypertarget{proofstep:4263779}{} 

One has \(A<B\). The last permutation break of the quartic
is at most \((w-a)/2\). In a tower take the closest quadratic
pair with relative break \(l=w-2a\) and use \eqref{calc:124a} with
\(\max(a,(a+l)/2)\). With no quadratic intermediate the last
break equals \(a=w/3\). Thus \(j\) strictly exceeds the last
permutation break. In particular the test field is disjoint
from the normal closure of \(D\), and \(E=DH\) is totally
ramified of degree eight. The three increments of \(E/H\) are
the original increments of \(D/F\). Indeed in the normal
compositum the last interval through \(j\) above the source
break contains just the quadratic test group. At each earlier
upper level the group is therefore the product of that group
and the projected source group. The subgroup function of
\(H/F\) is the identity through \(j\), proving the assertion
by the same upper filtration on the four letters. Wild inertia
is transitive in the product, giving total ramification.

Consequently the trace gains from \(E\) to \(H,D,F\) are
\begin{equation}\label{calc:155c}
\fitmath{.86\linewidth}{A/2,\qquad B-A/2,\qquad W=B+A/2 .}
\end{equation}
Also \(T_i=e_{i,E/H}\) satisfy
\begin{equation*}
\fitmath{.987\linewidth}{vT_2(y)\ge2v y+a/4,\qquad
 vT_i(y)\ge i v y+A/2\quad (i=1,3)}
\end{equation*}
by the same quartic estimates, now divided by two to account for
the normalization of the valuation on \(H\).

\proofstep{2}{The two offsets and the test quotient}\hypertarget{proofstep:4265217}{} 

Take the quartic refinement of \eqref{calc:112a} on grade \((s+1)/2-w\).
The test has a refinement on the entire grade \(j\),
ordinary at \(c\) on grades \(>(b-j)/2\). This follows from
\(3j>b-j\) and \(2j>(b-j)/2\) by the exact polar argument
of \eqref{calc:107b}. For this offset the formal Gaussian ratio in \eqref{calc:120b}
is the actual \(R_{x_A}\) of \eqref{calc:105f}. In fact \eqref{calc:154c} gives
\(v_F(x_A/c)\ge |k-t|+A\) since \(A<B\). Thus its height
\(h_x=\max(0,-v_F x_A)\) satisfies
\(h_x\le b-2j .\)
For a positive height the bound is strict. It suffices that
\(t+|k-t|+A>2j\), which follows from \eqref{calc:155a}.
We use grades \(I=j,\ J=b-2j+1\). On grade \(I\) both norm
and trace increments are ordinary for the scalar at \(x_A\)
since \(h_x<2j\). On grade \(J\) its norm term is killed.
The two residual phases on grades \(I\) through \(J-1\)
are exactly the two in \eqref{calc:105g}. The scalar norm phase is
\(\psi_F(-x_A N_{H/F} y)\), which is the difference of the
two formal quadratic phases by the trace-square identity.
Both formal phases vanish at grade \(J\), whose polar annihilator
is grade \(I\) in either case. This proves \eqref{calc:120b} here, with the
same argument also giving \(K_H(\xi,c)=G_H(c,u_H)\).
No assumption that the test is ordinary at the compact depth
minus its full different is made.

\proofstep{3}{The joint Tate calculation}\hypertarget{proofstep:4266628}{} 

Write \(z=\beta+q,\ z_E=z+c\), and use the product character
\(\Phi\) of \eqref{calc:108a}. On the joint field take the ordinary cutoff
\(v y>Y\) and residual cutoff \(v y\ge X\), where
\begin{equation}\label{calc:155d}
\fitmath{.86\linewidth}{Y=(M-A)/2,\qquad X=M/2-B .}
\end{equation}
These are dual in the raw pairing at \(z_E\) by \eqref{calc:155c}.
In particular \(X>0\), \(3Y>M\), and \(Y> X\).
On \(v y>Y\) every trace to an input field has order
\(>M/2\), by \eqref{calc:155c}. The two field second coefficients have
order \(>M-A\), sufficient for both raw kernels because
\(A<B\). The ground second coefficient has the additional
gain \(A\), by decomposing it through \(D\) as follows.
\begin{equation*}
\fitmath{.987\linewidth}{e_{2,E/F}(y)=\Tr_{D/F}N_{E/D}y+
                       e_{2,D/F}(\Tr_{E/D}y).}
\end{equation*}
Indeed \(2B-A>A\). Thus the product is ordinary at
\(z_E\) on this ideal. Its last nontrivial grade is on this
ordinary group since \(M-W-Y=X>0\), and Tate localization
gives the residual lattice of \eqref{calc:155d}.

For \(v y\ge X\) write \(S_i=e_{i,E/K}(y)\) for each input
\(K=D,H,F\), and \(A_K=A,B,0\), respectively.
The trace to \(D\) has order at least \((M-A)/2\), hence reaches
the refinement of \eqref{calc:112a}. The trace to \(H\) has intrinsic
grade at least \(M-2B+A>j\), and the ground trace has order
\(\ge M/2+A/2\). Moreover
\begin{equation}\label{calc:155e}
\fitmath{.86\linewidth}{2X=M-2B>(M-A)/2,\qquad
                    3X+W>M}
\end{equation}
by \(M+A>4B\). The first bound puts the quadratic and higher
increments over \(D,H\) in their true arithmetic ordinary
groups. The second kills \(S_1S_2,S_3\) after multiplication
by each field coefficient and taking the raw trace, since
\(S_3=N_{E/H}(y)\Tr_{E/H}(1/y)\) for \(K=H\).
There is no third coefficient for \(K=D\).
The remaining fourth coefficient over \(H\) is killed by
\(4X>M-B\), since \(M>3B\).

If the scalar is present, the ground second coefficient has
order \(\ge2X+A>M/2\) by its tower decomposition.
The ground cubic has order \(\ge3X+W>M\), by the third
Newton identity, and the product of the trace and second
coefficient also has order \(>M\). For the ground fourth
coefficient use the identity
\begin{equation*}
\fitmath{.987\linewidth}{e_{4,E/F}(y)=\Tr_{H/F}T_4(y)
      +\Tr_{H/F}(T_3(y)\overline{T_1(y)})
      +N_{H/F}T_2(y).}
\end{equation*}
The first two terms have order at least \(4X+B>M\).
The last has order at least \(4X+a/2>M\), using precisely
the scalar clause of \eqref{calc:155a}. In higher degrees the odd terms
have order \(\ge5X+B>M\) by pairing conjugates over \(H\).
The even terms have order \(\ge6X>M\), again by \(M>3B\).

It follows that dividing each norm by \(1+S_1\) contributes
only its second coefficient to the additive exponent. Thus
the residual phase is exactly the Gaussian of \eqref{calc:108e}.
Its formal integral localizes on the same lattice, giving
\begin{equation}\label{calc:155f}
\fitmath{.86\linewidth}{K_E(\Phi,z_E)=G_E(z_E,U) .}
\end{equation}
We use \eqref{calc:108f}--\eqref{calc:109i} as a formal identity with these offsets.
The source prescription is \eqref{calc:112a} and the test prescription at
\(1+x_A/c\) is the quotient just proved. Below, the other test
factor is the ground element \(G\ell_A\), giving \(\kappa(G\ell_A)\).
Above the full test norm is \(c^4 Z(c)\). Its four copies of
the base endpoint contribute
\((\lambda_{H/F}G_H(c,u_H))^4=(\lambda_{H/F}K_H(\xi,c))^4\),
precisely the normalized reference divided out in \eqref{calc:154a}.
The scalar-leading normalization uses \eqref{calc:86b} as in \eqref{calc:128a}.
This proves \eqref{calc:154a} without requiring a common quadratic compact
field.

\proofstep{4}{The required quartic digit}\hypertarget{proofstep:4270458}{} 

At \(s>4w\), the scalar correction \(\mu_D\) in \eqref{calc:112a} kills
every grade \(n>2(w-a)\). For a lower odd unit of grade \(n\)
the exponent in the normalized scalar ratio \eqref{calc:107c} has grade
at least
\(-s+n+2((s+1)/2-w)+2a=n+1-2(w-a)>0 .\)
For an upper odd unit \(1+\beta/t'\) of grade \(n\), its
residual support starts at grade \(2h'+1-w\), where
\(4h'=s+n\). This reaches the true source midpoint \(J_s\)
since \(n+2>w\). Hence the extra quartic refinement is one.
For \(n\equiv2\bmod4\) use \eqref{calc:107q} with grades \(1,n-1\).
The deeper unit is killed by the same bounds, since
\(n-1+2>w\). If \(n=2\) both units and their sum on the
line already have trivial value by these bounds. The exponent
difference for changing the shallower unit has grade at least
\(n-2(w-a)>0\) on each line, by the two residual calculations
after \eqref{calc:107q} with second-coefficient gain \(2a\) in quartic
grades. Ground grades above this bound are killed by the
last permutation break estimate already proved. Successive
cancellation to the cutoff of \eqref{calc:112c} proves the assertion.

The source increment in \eqref{calc:154b} has order \(\omega\)
of \eqref{calc:154f}, and \(4\omega=2(k-H_*)>2(w-a)\) by \eqref{calc:155b}.
Also \(H_*\le2j-M<A\), so it reaches the true midpoint.
For the scalar pullback use \eqref{calc:139c} and the scalar clause of \eqref{calc:155a}.
This proves \eqref{calc:154b}, and the comparison follows.

\proofstep{5}{Primitive cores}\hypertarget{proofstep:4271953}{} 

For a primitive quadratic core of Swan \(b_0\), pass to the
odd cubic with ramification index \(r_0\) of Proposition~\ref{calcs:D1.52}. In the original
scale use \(j=b_0/3,\ t=3j/2\) in \eqref{calc:155a}--\eqref{calc:155b}.
Multiply all depths and breaks by \(r_0\) for the proof.
The arithmetic line remains ordinary at the true midpoint by
the tame trace and higher norm bounds. The field increments
and wild different scale by \(r_0\), and the support proof
above gives the arithmetic endpoint on the cubic. The test
there satisfies \eqref{calc:154h} provided also
\(2(k-t)+\min(a/2,j/2)>j/4\), automatic for equal increments.
For the mixed source term of \eqref{calc:154h} use the same last paragraph
and the estimate at the end of \eqref{calc:154j} and its proof. Thus \eqref{calc:154i}
and the cubic differential give the ground signed comparison.
In particular for an equal-increment source, without a dominating
scalar, the new primitive range is
\(s>4w,\qquad 3s\le8b_0<3s+3w,\qquad s>2b_0 ,\)
subject to the scalar and tame restrictions already stated.
For a dominating scalar use \eqref{calc:155a} with \(k=h\).
\end{proof}

\begin{proposition}[Primitive tests inside the scalar boundary]\label{calcs:D3.11}
Let \(s>10e\) be odd. We use either a strict-pair block with \(s>6j\)
and \(l>j\), or an equal-increment source with \(s>6j+1\), where
\(j\) is the least increment. For a primitive core of odd Swan
conductor \(b=3d\), put \(k=\max(s/4,h)<2d\) and \(r=2d-k\).
The signed comparison holds in the following subrange of \(k<2b/3\).
\begin{equation}\label{calc:156a}
\fitmath{.86\linewidth}{\begin{aligned}
  8r&<j       &&\text{if } j<d,\\
  4r&<j-d/2   &&\text{if } j\ge d.
\end{aligned}}
\end{equation}
\end{proposition}
\begin{proof}
We first treat the strict-pair block of \eqref{calc:137b}, then give
the changes for equal increments.
We use the same scalar absorption, virtual quotients, tame Sylow
field, scaled units and flags as in Proposition~\ref{calcs:D3.5}. We may suppose that
\(4k+j<9d\) by \eqref{calc:147a} and \eqref{calc:150a}. In the second branch,
\(k>3j/2\) gives \(3j<4d-2r\). Together with \(4r<j-d/2\)
this implies \(j<4d/3,\ r<5d/28<d/5\), hence
\(4r<2d-j\). In both branches
\(4r<d,\qquad 6r<j,\qquad k>3d/2 .\)
With the notation of \eqref{calc:151c} the source relative arithmetic break
satisfies \(i>j\). Otherwise \(i\le j\le2e<4e\).
The untranslated \(\rho_0\) has odd grade, so its relative trace
has grade exactly \(-H_0+i/2\) by the conjugate difference
formula. This term dominates both the quadratic character
coefficient of grade \(-i\) and the trace ambiguity of grade
at least \(-H_0/2\), since \(H_0>2j\).
Thus the untranslated compact trace would have the same grade,
contrary to \(l>j\). In particular \(w=2j+i>3j\),
and \(w_N\ge w\) as in \eqref{calc:151c}. The translated source
estimates \eqref{calc:151c} remain strict since
\(3H/2-2D=j/2-3r>0\).

For \(j\ge d\) use \(b_1=d\) in place of \(2d-j\), and
the break \(2j-d\) for \(L/H'\) instead of \(j\).
At equality of the two breaks the test projective wild
four-group and the quadratic character of \(P/F\) are
independent even on the last upper group. Indeed the image
of that group in the product is a subdirect product stable
under conjugation. A proper subdirect product would give a
nonzero invariant linear functional on the four-group, which
is impossible by the order-three action. This argument on
the original upper group is unchanged by odd tame restriction.
Hence all three test quadratic breaks have the asserted
value over \(B\), and here \(i>b_1\).
For \(j<d\) retain the choices in Proposition~\ref{calcs:D3.5}.
In both cases \(D=3d-j,\ a_1=2D-b_1,\ i\le2H/3<D\).

We record the ordinary range used on both sides. In \(F\)-orders
the two increments \(p_T/z,\ n_T/z^2\) have orders at least
\(d-r,d-2r\). Since \(4(d-2r)>2k-j\), they reach the
enhanced ordinary grade. For a dominating scalar these
increments reach its ordinary pullback as well. In fact
on any quartic tower with breaks \(j,i\) or \(j,l\)
as above, on grades \(v>2k-j\) in quartic units,
the trace reaches ground grade \(>k/2\) and all higher
norm terms reach ground grade \(>k\). This follows from
\eqref{calc:139c}, using \(2(2k-j)+2j=4k,\ w>3j,\ k>3j/2\).
In particular the arithmetic line \(\nu\) in the smaller
different argument of \eqref{calc:151k} has ordinary coefficient \(z_A\)
on
\begin{equation}\label{calc:156b}
\fitmath{.86\linewidth}{I=\lfloor2k-j\rfloor+1}
\end{equation}
since \((s-w)/2<2k-j\). The compact label has the indicated
ordinary range before taking the tame extension. No compact
base change is used.

\proofstep{1}{The larger arithmetic different}\hypertarget{proofstep:4276955}{} 

Suppose first \(w>2d+8r\). This always holds for \(j\ge d\),
since \(2j>d+8r\) and \(w>3j\).
In \eqref{calc:151d} the first unit reaches the ordinary group by \eqref{calc:156b}
and its preceding estimates. Replacing the denominator in the
linear phase costs order at least \(-2r+w_N/4>0\)
after trace. The four orders in the other norm are all
\(>3d/4\). We use \(w_N>2d+8r\) in the first, \(j>6r\)
in the second, and \(r<d/4\) in the third and fourth.
The central argument is strictly ordinary by the same bounds.
For the exponents of degrees two through four the three margins
are
\begin{equation*}
\fitmath{.987\linewidth}{j/2-2r,\quad w_N/4-3r,\quad d-4r .}
\end{equation*}
Indeed the trace of the fifth power has grade at least
\(-7d\), using \(p_T^5-5p_T^3n_T+5p_Tn_T^2\).
All three margins are positive, proving \eqref{calc:151d}.

In \eqref{calc:151e} the relative grade of \(\Delta_0/c_0\) is at least
\(b_1\) if \(j<d\), and at least \(3d-2j>0\) otherwise.
Thus the norm errors have the two old bounds
\(-4d+j,-9d/2+2j\), and, when \(j\ge d\), one more
bound \(-3d\) from the pure norm. The products with the
reciprocal trace have respective grades at least
\begin{equation*}
\fitmath{.987\linewidth}{i/2-2r,\qquad w/2-d/2-2r,\qquad
             d-j+i/2-2r .}
\end{equation*}
The first two are positive by \(i>j\) and the bound for \(w\).
The last is greater than \(d-j/2-2r>0\) where it occurs.

Now \(8k-18d+w=w-2d-8r>0\), so \eqref{calc:151g} applies.
One has \(2(H-D)=2d-4r>b_1\), hence also \(>b_R/2\)
since \(b_R/2=b_1-i/2\) for \(i\le b_1\) and \(b_R/2=b_1/2\)
otherwise. The margin \(2H-3D+b_1/2\) for the polar term
is \(j/2-4r>0\) if \(j<d\), and \(j-d/2-4r>0\) otherwise.
When \(q_*\ge0\) we have \(i\ge2d-4r>b_1\),
\(i-b_1>q_*\), and
\(2q_*\le(4d-4j+16r)/3<b_1 .\)
In the first branch use \(8r<j<d\), and in the second use
\(4r<j-d/2\). This proves the strict precisions of \eqref{calc:151h}--\eqref{calc:151i}.
Finally \(3k-6d+l/2=l/2-3r>0\) allows the same last
substitution and descent.

\proofstep{2}{The smaller arithmetic different and the reference residual}\hypertarget{proofstep:4279010}{} 

Suppose \(w\le2d+8r\). Then \(j<d,\ 8r<j\),
\(w<2d+j\) and \(i<2d-j=b_1\). Thus
\(\min(3H/2,2H-i)>2D\) by \(j>8r\), which proves
\eqref{calc:151j} for the two uncorrected reciprocal traces. The last
permutation break of the arithmetic quartic is at most
\((w+i)/4=(j+i)/2<d\). Equivalently the larger of the
two steps \(j,i\) remains below the corresponding test
break under successive restriction. In the notation of \eqref{calc:151k},
\(E/R\) has break \(4d-w\), and \(E/H'\) has a quadratic
tower with unchanged breaks \(j,i\). In particular its
second minor gains \(j/2\) in normalized \(H'\)-units
by \eqref{calc:139c} applied to that tower.

We use \(S=4k\). The arithmetic line \(\nu\) has Swan \(S-w\)
by \eqref{calc:156b}, since \(S-w>2k-j\).
Its pullback to \(E\) is ordinary at \(z_A\) on grade
\(S-w+1\). Indeed the trace to \(R\) has grade at least
\(\lceil(S+4d-2w+1)/2\rceil>2k-j\) by \(w<2d+j\),
and the quadratic norm is above Swan. The residual grade
on \(E\) is \(J=S-4d=4d-4r\). The trace from that grade
to \(H'\) has grade at least \((J+w)/4>d\).
The second minor there has grade at least
\(J/2+j/2>2d\), and the remaining terms have grade
at least \(3J/4>2d\). Thus the test pullback is ordinary
on the full residual group, giving the common integral in
the numerator calculation of \eqref{calc:151k}.

For the reference integral on \(R\) the residual grade is
\begin{equation*}
\fitmath{.86\linewidth}{J_R=S+1-w-I\ \ge\ 2k+j-w\ >\ 4d-w .}
\end{equation*}
Here \(I\) is the ordinary grade \eqref{calc:156b}, larger than
half the Swan. This kills the quadratic reference.
The pullback of \(\Omega_K\) is killed there too. For the trace
use \(J_R+w>4d\). For the second minor use
\(2J_R+2j\ge 8d-4r+4j-2w>4d\) by \(w\le2d+8r,\ j>8r\).
For degrees three and four use \(J_R>2d-2r\) and \(r<d/8\).
This proves \eqref{calc:151k} and identifies its central reference by
the same matched scalar calculation. On the compact side
\(p_T/z_N\) is ordinary by \eqref{calc:156b} and the trace of this
increment has order at least \(d-r+w_N/4>d\), while
all higher norm terms have order \(>d\). Thus its norm
increment is killed by \(\Omega\) as required.

The field values now give
\(\psi_K(4p_i+n_i A_i)\) as in \eqref{calc:151k} by \eqref{calc:156b}.
We use \eqref{calc:151j} to replace \(A_A\) by \(A_N\).
In comparing \(\xi(Z_A(c_A))\) with \(\xi(Z_N(c_A))\)
the linear difference has order \(>3d/2\).
For the higher terms use
\begin{equation*}
\fitmath{.987\linewidth}{2k-3d+j/2>d,\qquad 3(k-3d/2)+w/4>d,\qquad
       4(k-3d/2)>d}
\end{equation*}
on both polynomials, so that all these terms are killed.

To check \eqref{calc:104c} with the common polynomial \(Z_N\), put
\(A=A_N,\ Z_N(c_i)=\ell_i-n_i r_i/c_i\) as at the end of
Proposition~\ref{calcs:D3.7}.
Then
\begin{equation*}
\fitmath{.987\linewidth}{v_K A>2d,\quad v_K(\ell_i-1)>d,\quad v_K(r_i-A)>3d,\quad
 v_K\big(Z_N(c_i)-1\big)>d/2 ,}
\end{equation*}
where the valuation is extended to the quadratic field.
Indeed by \eqref{calc:139c} the coefficients of degrees one through
three have orders strictly above \(2d,4d,6d\), respectively,
since \(j>8r,\ w_N>3j\). The last has order \(8d-4r\).
Reduce by \(c_i=p_i-n_i/c_i\) with \(v_K p_i\ge-d\),
\(v_K n_i=-3d\). In the degree-four term the constant and
reciprocal coefficients cost at most \(6d,4d\), respectively,
in the stated convention for \(\ell_i,r_i\).
These are the boundary bounds used in the proof of Proposition~\ref{calcs:D3.7}. Together with \eqref{calc:104b}, they give the same two-factor reduction of \eqref{calc:104c}: the result is \(\psi_K(A\Delta n)\), of order at most two, as required in \eqref{calc:151k}. The same odd-degree descent proves \eqref{calc:156a}.

\proofstep{3}{Equal increments and coincident projective breaks}\hypertarget{proofstep:4283180}{} 

Take \(j=a\) in \eqref{calc:156a} with \(s>6a+1\) before scaling.
Choose the flag \(R/B/K\) of \eqref{calc:153a}, so \(i=j\) in the
scaled units and \(w_N=w=3j\). We use the same relative polynomial
on the two sides before any scalar translation, and the shifts in
\eqref{calc:153a} if there is a dominating scalar. Since \(H_0>2j\),
the trace term of grade \(-j\) is absorbed by the ambiguity of
grade \(-H_0/2\) already before a shift. Thus \eqref{calc:151c} holds with
\(l=i=j\) also in the absence of a scalar. In \eqref{calc:151j} the two
reciprocal traces are identical. The strict bounds needed above
follow from \(w_N=w=3j,\ 6r<j\) in place of \(w>3j\).
For \(j\ge d\) the inequality \(3j>2d+8r\) still holds
by \(4r<j-d/2\). For \(j<d\) and the smaller different
use \(3j\le2d+8r<2d+j\). In particular for this branch the
two steps have breaks \(j=i<d\) and both persist on passing to
the test quadratic.

To verify the ordinary range before any scalar translation,
use \eqref{calc:139d} on the coefficient in Proposition~\ref{calc:131}. Here it suffices
that \(s>6j+1\), exactly as in \eqref{calc:147a}. The odd-line estimates
actually kill every grade \(v>2j\) for \(w>1\).
At a missing even grade \(v\equiv2\bmod4\), the positive
integer \(3v-2w\) is divisible by four, so \(v-1>2j\).
We use \eqref{calc:107q} with this last grade for the change on the odd line.
For \(w=1\), \eqref{calc:107r} suffices directly since \(s>10e\).
Consequently the label is ordinary at every grade \(v>2k-j\)
since \(2k-j>2j,\ 2k-j>(s-3j)/2\). This proves the input
used at \eqref{calc:156b}, and \eqref{calc:139c} treats a scalar translation.
All uses of \(i>j\) or \(l>j\) in the positive margins above
now permit equality, since the lower bounds \(j/2-2r\),
\(d-j/2-2r\) when \(j\ge d\), and \(j/2-3r\) are strict.

When \(j=d\), the quadratic \(B/K\) chosen from the source
need not descend to the original field. Of the three quadratic
test characters over \(K\), at most one agrees on the last
upper group with the character of \(B/K\), since their pairwise
products also have break \(d\). Choose \(H'\) avoiding it.
Then \(L=BH'\) has both relative breaks \(d\), as needed
for \eqref{calc:151e}. Here \(i=b_1=d,\ a_1=3d\).
If \(L=R\), the restriction of the test to \(R\) is a
sum of two lines whose raw linearizers are \(c,\bar c\).
The raw high scalar coefficient is exactly their product
\(N\), by the sum rule. This gives \eqref{calc:151g} with just \(N\).
If \(L\ne R\), the two breaks of \(U=LR\) over \(L,R\)
are equal, say \(I=b_R\le d\), with zero for the unramified
case. For positive \(I\) the polar gain in \eqref{calc:151g} is
\((a_1-I+b_R)/2=3d/2\) and the pure gain is
\(a_1-I\ge2d\). Thus the polar margin is still \(d/2-4r>0\)
and the pure term is killed as well. For zero break take
\(\delta=0\) and apply unramified covariance. In all these
cases \(q_*=d-2d+4r<0\), so no determinant term survives.
For \(j\ne d\) the choices already used in Proposition~\ref{calcs:D3.5} and \eqref{calc:156a}
apply with no coincident-break issue.
This proves \eqref{calc:156a} also for equal increments.

In particular, for every odd \(s>12e\), \eqref{calc:156a} applies to
both families with \(j\) the intrinsic first increment of \eqref{calc:140a}.
It treats a range of \(k<2b/3\). It does not settle that
whole interval.
\end{proof}

\section{Equal increments and cubic displacement}\label{sec:group-D3.12}\runningguide{Part \thepart\quad\S\thesection\qquad Equal increments and cubic displacement}

At equal increments the scalar term can cancel. We retain the
cubic displacement in the norm expansion to determine how the
endpoint changes under transport of the quadratic coefficient.

\subsection{Equal increments and scalar cancellation}

\begin{proposition}[Equal increments in the inner comparison range]\label{calcs:D3.12}
In the equal-increment case of \eqref{calc:140a}, write \(w=3a\).
For odd \(s\) satisfying
\begin{equation}\label{calc:157i}
\fitmath{.86\linewidth}{s>12e,\quad s>16e-3a,\quad s>16e-2a-1,}
\end{equation}
the bijection of Proposition~\ref{calc:146h} preserves all signed rank-one and
rank-two tests, including every scalar translate. This conclusion holds
for every residue degree and, in particular, for every equal-increment
source at odd \(s\ge16e-1\).
\end{proposition}
\begin{proof}
We use the character presentation in \eqref{calc:139a} with equal increments
\(a=w/3<2e\), odd \(s>12e\), and a true arithmetic coefficient
\(\beta\) after any lower scalar move. For the ramified quadratic
test and the upper and lower references use \eqref{calc:154a}, \eqref{calc:149a} and
the notation of \eqref{calc:155a}. Put
\begin{equation*}
\fitmath{.987\linewidth}{A=w/4=3I/2,\qquad I=a/2,\qquad B=j/2,\qquad
      t=b/2,\quad k=\max(s/4,h),\quad M=\max(k,t).}
\end{equation*}
We shall compute the arithmetic endpoint \eqref{calc:154a}
and verify the source value in \eqref{calc:154b} separately.
The range for this calculation is
\begin{equation}\label{calc:157a}
\fitmath{.86\linewidth}{\begin{gathered}
    3j\le b<4j,\quad k\le2j,\quad M+A>4B,\\
    M+I>4B\quad\text{if the scalar is dominant}.
 \end{gathered}}
\end{equation}
In fact \(k>3e\ge3B\). With \(H_*\) as in \eqref{calc:154b},
\[
 H_*=4B-M-3(t-k)_+<A .
\]
When the scalar dominates, \(H_*=4B-M<I\), so
\eqref{calc:154g} holds as well. The last step of
Lemma~\ref{calcs:D3.8} now supplies the source value at \(1+W\)
using \eqref{calc:139d}. It remains to prove the arithmetic endpoint. For \(B\le I\) the last two inequalities
in \eqref{calc:157a} are automatic. As in \eqref{calc:149a}, either \(q=0\) or
\(-v q=h=k>\max(t,s/4)\).
Write \(d=c+q,\ z_E=\beta+d,\ E=D\otimes_F H\) and
\(T_i=e_{i,E/H}\). Let \(\theta,\xi,\chi\) be the arithmetic
source line on \(D\), the test line on \(H\) and the scalar
on \(F\), respectively, with \(\chi=1\) if \(q=0\).
As in \eqref{calc:121b}, \(\Phi\) is the product of their norm
pullbacks to \(E\) and \(U\) is the sum of their offsets.
Valuations extend \(v_F\), with the minimum on products.

\proofstep{1}{Arithmetic offsets and the two scalar supplements}\hypertarget{proofstep:4288329}{} 

Take \(K=\lceil w/2\rceil\) in Proposition~\ref{calc:131} when \(w>1\), with
\(f=K/4,\ g=A-f>0\). Thus \(s/4>4f\).
Under \eqref{calc:157a} the case \(w=1\) is covered by
\eqref{calc:155a}--\eqref{calc:155b}. Indeed \(w-a=2/3\) and
\(k-H_*\ge2k-2j>2e\), and the last inequality of
\eqref{calc:157a} is the scalar proviso of \eqref{calc:155a}.
Take the source refinement of \eqref{calc:131e}--\eqref{calc:131f}, including the
cubic on its stated domain. The coefficient \(d_1\) of \eqref{calc:131f}
at one has order at least \(-I\) by \eqref{calc:139d}. The source correction
at \(F_A=N_{E/D} z_E\) is the formal Gaussian prescription
times exactly
\begin{equation}\label{calc:157b}
\fitmath{.86\linewidth}{\psi_H(-N_D(d_1)d^3/P_\beta(-d)).}
\end{equation}
For the fourth term use the partial fractions of \eqref{calc:121b}.
The cubic is one. By \eqref{calc:125c} with precision \(g\), the square
of the sum \(S\) there has order at least
\(\min(M+B,s/4+g)>3I\). The trace gain \(B\) uses the geometric
expansion in the strict depth order. Thus
\(v(d_1^3 S)>-A\). The fourth term itself is one whenever
\(M+B>4I\).

We use the test refinement on grade \(j\) and its scalar
quotient \eqref{calc:120b} as in \eqref{calc:155a}. In fact \(v_F(x_A/c)\ge |k-t|+\min(A,B)\), so its height is \(<b-2j\) by
\(M+\min(A,B)>4B\). Thus the arithmetic argument of \eqref{calc:155a}
at grades \(j,b-2j+1\) applies. It suffices by \eqref{calc:108f}--\eqref{calc:109i}
to prove that the joint Gaussian acquires exactly \eqref{calc:157b}.
The normalizations at \(c^4\) and the ground scalar are as in \eqref{calc:155f}.

\proofstep{2}{Test break larger than the source increment}\hypertarget{proofstep:4289856}{} 

When \(B>I\), the test break exceeds the last source break,
which is \(a\) by \eqref{calc:139a}. The unchanged increments over \(H\)
give \eqref{calc:155c}, with \(W=B+A/2\), even when \(B<A\).
Here \eqref{calc:157b} is trivial since \(M>3I\).
We use \(X=M/2-B,\ Y=(M-A)/2\) exactly as in \eqref{calc:155d}.
To check ordinariness at \(v y>Y\), the source trace has
order \(>M/2+B-A>(M-A)/2\). The other traces have order
\(>M/2\). The source norm is in the raw kernel, while
\(vT_2(y)>M-A+I/2=M-I>M-B\).
The gain of the ground second coefficient is at least
\(\min(A,2B-A+I)=A\). The cubic over \(H\), or over \(F\),
is killed by \(3Y+W>M\), and \(4Y>M\) since \(M>3I\).
These are the only changed ordinary estimates in \eqref{calc:155d}.

On the residual lattice the source trace has order at least
\((M-A)/2\), reaching \eqref{calc:131e}, and its cubic is killed by
\(3(M-A)/2+A>M\). The test trace has intrinsic grade
\(\ge M-2B+A>j\). Every higher increment reaches the true
ordinary group. For the source use \(2X>(M-A)/2\) and for
the test use \(2X>(M-B)/2\). All remaining inequalities
in \eqref{calc:155e}--\eqref{calc:155f} apply, with second coefficient gain \(I/2\)
for \(T_2\) and \(4X+I>M\) when the scalar is present.
This proves the assertion in this order of breaks.

\proofstep{3}{Equal or smaller test break}\hypertarget{proofstep:4291202}{} 

Suppose \(B\le I\). Work first with a quadratic tower
\(D/R/F\), both breaks \(a\), and put \(M_0=RH\) in the
étale sense. We use the trace gains of \eqref{calc:148b} with \(C=I/2\).
Explicitly the gain \(r\) from \(M_0\) to \(R\), the gain
\(\ell\) from \(E\) to \(D\), and a lower bound \(\Gamma\)
for the gain of \(T_2\) are
\begin{equation}\label{calc:157c}
\fitmath{.86\linewidth}{\begin{aligned}
 (r,\ell,\Gamma)=(B/2,B/4,I-B/2)
       &\qquad\text{if } B<I,\\
 0\le r\le I/2,\quad 2\ell\le r,\quad \Gamma=2\ell
       &\qquad\text{if } B=I.
\end{aligned}}
\end{equation}
For \(B=I,r<I/2\), one has \(2\ell=r\).
Write \(W=A+\ell\) for the ground gain and \(W-B\)
for the gain to \(H\). Set
\begin{equation*}
\fitmath{.987\linewidth}{X=M/2-I,\quad Y=(M-W)/2,\quad Z=M-W-X=M/2-I/2-\ell,
 \qquad p_*=I/2-2\ell\ge0 .}
\end{equation*}
Then \(0<X<Y<Z\) and \(Z-p_*/2=(M-A)/2\ge Y\).

Let \(\Psi(x)=\psi_E(z_E x^2/2-Ux)\) be the formal joint phase
as in \eqref{calc:121e}, and put
\(\mathcal A(x)=\psi_E(z_E x)/\Phi(1+x)\).
On the lattice \(v x\ge X\) their relation is
\begin{equation}\label{calc:157d}
\fitmath{.86\linewidth}{\mathcal A(x)=\Psi(x)
       \psi_H(-d T_4(x))\,\psi_F(-q N_H T_2(x)).}
\end{equation}
Here are the estimates proving it. The source trace has order
at least \(X+\ell\), in \eqref{calc:131e} since \(A+f\ge2I\), and its
cubic is killed by \(3X+A>M\). The test trace has intrinsic
grade \(\ge M+I+2\ell-2B>2B=j\). The ground trace reaches
its ordinary range. Both field second and higher increments
are ordinary since \(2X>(M-A)/2\) and
\(2X+\Gamma>(M-B)/2\) by \eqref{calc:157c} and \(M>3I\);
the latter inequality also holds for \(T_4\), using
\(4X>(M-B)/2\). The third increments and the products of
a first and a second are killed by \(3X+W>M\).
For the ground second coefficient the gain is at least
\(\min(A,2\ell+I)=2\ell+I\), giving order
\(\ge M-I+2\ell>M/2\). In degree four use the decomposition
through \(H\) in \eqref{calc:155f}, retaining both the trace of \(T_4\)
and the norm of \(T_2\). Its other term is killed by
\(4X+2W-B>M\). In degree five use
\(\Tr_H(T_4\bar T_1+T_3\bar T_2)\), of order
\(\ge5X+W>M\), and in higher degrees use \(6X>M\).
This proves \eqref{calc:157d}. On \(v x\ge Y\) both extra phases vanish,
since \(4Y+B>M\) and \(2Y+\Gamma>M/2\).

The Gaussian is additive on \(v y>Y\), with representative
\(\psi_E(-Ly)\), and we put \(x_*=L/z_E\).
On this lattice all three traces are ordinary on their true
groups since \(W\ge A,B\). The trace-square expansion therefore
gives
\begin{equation}\label{calc:157e}
\fitmath{.86\linewidth}{\psi_E(-Ly)=\psi_D(-\beta N_{E/D}y)\,
            \psi_H(-d T_2(y))\,\psi_F(-q N_H T_1(y)).}
\end{equation}
We now identify the representative to the precision
\begin{equation}\label{calc:157f}
\fitmath{.86\linewidth}{v\left(L-r_d(d_1-d_H(1))-d_H(q)\right)
                         \ge X-M+p_*/2.}
\end{equation}
Here \(d_H(t')\) represents
\(\psi_F(t'N_H u)=\psi_H(d_H(t')u)\)
on \(v u>(-v t'-B)/2\), as in \eqref{calc:130b}, with
\(v d_H(t')\ge v t'/2-B\), and \(d_H(0)=0\).

For \(B<I\), take \(r_d\in M_0\) as in \eqref{calc:127d}.
For \(B=I,r=I/2\) use the same \eqref{calc:127d} in \(M_0/H\)
of trace gain \(I/2\), including when \(2\ell<r\).
For \(B=I,r<I/2\) take \(r_d\in D\) as in \eqref{calc:127f},
approximating first in \(R\) by the trace-one projection.
In all cases \(v r_d=v d/2\), and
\begin{equation}\label{calc:157g}
\fitmath{.86\linewidth}{v(T_2(r_d y)-d T_2(y))\ge2v y+v d+I/2 .}
\end{equation}
Indeed the gain in \eqref{calc:127d} is \(\Gamma+I-B/2\) when
\(B<I\) and \(2\ell+I/2\) at \(r=I/2,B=I\). In \eqref{calc:127g}
the gain is \(\min(r+I/2,I-r)\).

Test \eqref{calc:157e} on \(v y>(M-A)/2\). Its first factor is one.
The second is unchanged on replacing \(d T_2(y)\) by
\(T_2(r_d y)\). For \(B<I\) use the stronger gain
\(2I-B\ge A-B\) in \eqref{calc:157g}, and for \(B=I\) use \(I/2=A-B\).
Set \(x=r_d y\), so \(v x>-A/2\). In the identity \eqref{calc:148h}
the term \(\Tr_{D/F}N_{E/D}x\) is killed
and \(e_{2,D/F}(\Tr_{E/D}x)\) is represented
by \(d_1\). Retain the remaining term
\(-N_H T_1(x)\) through its additive representative \(-d_H(1)\).
Indeed \(vT_1(x)>A/2+\ell-B\ge-B/2\). Likewise
\(vT_1(y)>M/2+A/2+\ell-B\ge(M-B)/2\), so the final
factor of \eqref{calc:157e} uses \(d_H(q)\). Raw duality on this open ideal
gives \eqref{calc:157f}, since \(-W-(M-A)/2=X-M+p_*/2\).
In particular \(v x_*\ge X\).

Both stationary integrals are on the coset
\(x_*+\{v y\ge Y\}\), by \eqref{calc:157d}--\eqref{calc:157e} and the polar pairing.
Indeed \eqref{calc:157f} gives ordinariness at \(v y>Z\) and the correct
last grade since \(Z<M-W\). We use the change of coordinates of
\eqref{calc:148a} there. The multiplicative translation by \(1+y\) versus
the additive translation by \(y\) gives the same phase ratio
\(\Psi(y)\psi_E(z_E x_* y)\) for \(v y\ge Y\).
Thus the quotient of the two integrals is precisely the product
of the two extra terms of \eqref{calc:157d} at \(x_*\).

\proofstep{4}{Evaluating the quartic norm at the centre}\hypertarget{proofstep:4296195}{} 

For \(B<I\), \(2X+\Gamma=M-I-B/2>M/2\), killing the scalar
norm of \(T_2\). In \eqref{calc:157f} the two \(H\)-representatives have
additional order at least \(I-B\) relative to \(X-M\).
Consequently
\(v(x_*-d_1r_d/z_E)\ge X+(I-B)/4.\)
The quartic norm can be evaluated at this approximant.
The required gain over \(4X\) is \(4I-M-B<I-B\).
Odd-degree changes gain \(W-B\), the second-degree change gains
at least \(\Gamma+(I-B)/2\), and the pure fourth change gains
\(I-B\), by normalizing at the approximant and using the trace
and second-coefficient bounds. If the approximant vanishes use
the pure fourth estimate. Also
\(N_{E/H} r_d/d^2\) has relative precision \(2I-B\) by \eqref{calc:127d}.
Thus the fourth term gives exactly \eqref{calc:157b}.

For \(B=I\), the fourth terms are both trivial as
\(4X+B>M\). The remaining assertion is
\begin{equation}\label{calc:157h}
\fitmath{.86\linewidth}{v T_2(x_*)>M/2 .}
\end{equation}
If \(p_*=0\) use \(\Gamma=I/2\) directly. Otherwise
the error term of \eqref{calc:157f} divided by \(z_E\) has order
at least \(X+p_*/2\), and its second coefficient has
order \(\ge2X+p_*+\Gamma=2X+I/2\). Every polarization
between terms of order \(\ge X\) gains \(W-B\ge I/2\).
A product of an element of \(D\) and one of \(H\) has
second-coefficient gain \(I\). Sums of such products each
of order \(\ge X\) therefore have second coefficient
of order \(\ge2X+I/2\). This applies to \(d_H(q)/z_E\)
by geometric expansion, and also to
\(r_d(d_1-d_H(1))/z_E\) when \(r_d\in D\). If instead
\(r_d\in M_0\), apply \eqref{calc:157g} to
\(y=(d_1-d_H(1))/z_E\), which is such a sum with constituent
orders \(\ge M-I\). Both \(d T_2(y)\) and the substitution
error have order \(\ge2X+I/2\). This proves \eqref{calc:157h} since
\(2X+I/2>M/2\).

If the source has no quadratic intermediate, first make the tame
cubic extension of \eqref{calc:127a} for the valuation estimates. The
representatives \(L,d_1\) persist by the trace argument there,
or by \eqref{calc:148h} and the polar gain as at the end of \eqref{calc:148a}.
The fields and trace gains keep the stated normalized orders.
The inequalities descend, and the comparison of the additive
phases descends by the odd power. This completes \eqref{calc:154a}.

For a primitive test use the cubic descent \eqref{calc:154h}--\eqref{calc:154i}.
The same hypotheses in the original scale with \(j=b_0/3\)
give the primitive comparison. In particular the unshifted
condition is \(8b_0<3s+3w\) in the new range \(3s\le8b_0\).
For the whole scalar orbit one may impose
\(8b_0<3s+2w\), since then every dominating scalar satisfies
the extra inequality of \eqref{calc:157a}.

\proofstep{5}{All signed tests for equal increments}\hypertarget{proofstep:4298878}{} 

These are strict inequalities. Indeed all minimal ramified
quadratic inductions may be taken with \(b\ge3j\) by the
least-break argument. We use Proposition~\ref{calcs:D3.6} unless \(3j\le b<4j\)
and \(k=\max(s/4,h)\le2j\). For a primitive test use
\(j=b/3\) and \eqref{calc:153a} unless \(k<2j\). In the latter case
the comparison is over the tame cubic in the scaled valuation.
In either case \(j\le2e,\ k>3j/2\), and
\(k+3a/4>4e\ge2j .\)
If the scalar dominates, \(k-s/4\ge1/4\) and
\(k+a/2\ge(s+1)/4+a/2>4e\ge2j .\)
Thus the required scalar proviso also holds. This proves
\eqref{calc:157i} by the preceding comparison, Proposition~\ref{calcs:D2.28} and multiplicativity.
The result concerns all residue degrees. It includes every
equal-increment source at odd \(s\ge16e-1\). Indeed for \(w>1\)
the three strict inequalities hold. For \(w=1\) the only
additional level is \(s=16e-1\). Here the ordinary arithmetic
grade is \(\lfloor(s-w)/2\rfloor+1=(s+1)/2\), exactly
the grade of \eqref{calc:112a}. This is the same fixed-coefficient
inverse used by Proposition~\ref{calcs:D2.10} with \(K=1\).
Primitive tests follow from \eqref{calc:153a}. For ramified
inductions Proposition~\ref{calcs:D3.6} leaves only \(j=2e,\ M\le4e\).
If the scalar dominates, \(k=M=4e\), so \eqref{calc:155a}
applies. Otherwise \(q=0,\ t\le4e-1/2<k\) and
\(k+A=4e=2j\). Apply the lower midpoint calculation
\eqref{calc:171a} below, since \(4(j-A)=8e-1>2(w-a)=4/3\).
That calculation uses only the scalar correction
\eqref{calc:112a}, the two integrals and the reducible reference,
independently of its subsequent boundary consequence
Proposition~\ref{calcs:D3.26}.
\end{proof}

\begin{proposition}[Strict pairs at the first boundary conductor]\label{calcs:D3.13}
At \(s=16e-1\), the full signed comparison holds for every strict
closest-pair presentation \(D/R/F\) with first break \(i\), relative
break \(b'\), and wild different \(w\) satisfying
\begin{equation}\label{calc:158a}
\fitmath{.86\linewidth}{D/R/F,\qquad i<b',\qquad
             b'\le4e-1,\quad w=2i+b'\le8e-2 .}
\end{equation}
The same assertion holds in the corresponding adapted compact family
of \eqref{calc:140a}.
\end{proposition}
\begin{proof}
We apply Proposition~\ref{calc:131} with \(K=4e-1\), compatible with Proposition~\ref{calc:146h} by Proposition~\ref{calcs:D2.16}.
Indeed \(s-2i>3b'\) by \eqref{calc:158a} and
\(s>4K\), and Propositions~\ref{calcs:D2.13}--\ref{calcs:D2.16} give the overlap with the enhanced
block. The relative compact and arithmetic breaks agree
by \eqref{calc:134b}. Alternatively Proposition~\ref{calcs:D2.10} gives a character induction for
this compact presentation and the ordinary companion precision
\(n=8e>w\) preserves the two breaks by \eqref{calc:131b} and Proposition~\ref{calcs:D2.16}.

Only a ramified test of break \(j=2e\) and odd core Swan
\(3j\le b<4j\) remains by Proposition~\ref{calcs:D3.6}, \eqref{calc:153a} and the least-break
presentation. Move all lower scalars to the source. The test
depth \(b/2\le4e-1/2\) is strictly smaller than the source depth.
The remaining scalar is absent or of height \(4e\).
Put
\begin{equation}\label{calc:158b}
\fitmath{.86\linewidth}{\begin{gathered}
 D_0=s/4=4e-1/4,\qquad M=k=4e-\epsilon,\qquad
 \epsilon=1/4\ \text{or}\ 0,\qquad B=j/2=e,\\
 I=i/2,\quad C=b'/4,\quad A=w/4,\quad f=K/4=e-1/4 .
 \end{gathered}}
\end{equation}
For \(w\le K\) use \eqref{calc:155a}, since \(w\ge4\),
\(M+A>4e,\ i/2>4e-M\), and \(w-i<2M-4e\).
Otherwise \eqref{calc:131g} gives odd \(w\), so
\begin{equation*}
\fitmath{.987\linewidth}{g=A-e\ge1/4,\quad A\le2e-3/4,\quad
            g\le I-1/4,\qquad C\le e-1/4 .}
\end{equation*}
The case \(w=4e\) is thus excluded. At the true coefficient
of Proposition~\ref{calcs:D2.10} the source correction kills \(U_D^{8e-1}\).
Indeed both odd-line bounds after \eqref{calc:131f} are strict there,
the missing even grades use \eqref{calc:107q}, the ground character is
trivial there by the discriminant estimate of Proposition~\ref{calcs:D2.10}, and
both supplementary cutoffs are smaller. The genuine arithmetic
label is ordinary there as well. Thus \eqref{calc:154b} holds, since
\(4(k-j)\ge8e-1\) and the scalar case has \(k=4e\), where
the norm trace and higher minors are ordinary by \eqref{calc:139c}.
We need only \eqref{calc:154a}. We use the test refinement and quotient
as in \eqref{calc:155a} since \(M+\min(A,B)>4B\).

\proofstep{1}{Centre and actual localization}\hypertarget{proofstep:4303534}{} 

We use the fields and gains of \eqref{calc:148b}, writing \(W=A+\ell\),
\(T_i=e_{i,E/H}\), and \(z_E=\beta+c+q,\ d=c+q\).
In the joint estimates take
\begin{equation*}
\fitmath{.987\linewidth}{X=(M-A-e)/2,\qquad Y=(M-W)/2,\qquad Z=M-W-X,
   \qquad \Gamma_0=g-e+2\ell .}
\end{equation*}
For \(I<e\) we have \(r=e-I/2\), and for \(I=e\) we have
\(r\le e/2\). The gains \(\Gamma_1,\Gamma_2,\Gamma\) are as
in \eqref{calc:148b}. The second minor on \(D/F\) has gain
strictly greater than \(g\), namely at least \(A-f\)
by \eqref{calc:131c}. Thus the proofs of \eqref{calc:148c} and \eqref{calc:148d}, which use
no lower bound on \(M\) beyond the indicated trace domains, give
\begin{equation}\label{calc:158c}
\fitmath{.86\linewidth}{\begin{aligned}
  v x_*&\ge X+m_0/2,\qquad
      m_0=\min(e-2\ell,\Gamma-\Gamma_0,g),\\
  vT_1(x_*)&>(M-e)/2 .
 \end{aligned}}
\end{equation}
Indeed \(2\ell<e\) by \eqref{calc:148b}, using \(A>e\).
When \(\ell=0\), \(\Gamma-\Gamma_0\ge e-g\), whence
\(m_0\ge1/4\). Otherwise \(\ell\ge1/8\).
Consequently the source trace reaches the original lattice
\((D_0-A-f)/2\) in \eqref{calc:131e}, since
\(X+m_0/2+\ell\ge(D_0-A-f)/2\).

We require \(v T_2(x_*)>(M-e)/2\), and in the scalar case
the stronger estimate \(v T_2(x_*)>M/2\).
In fact
\begin{equation}\label{calc:158d}
\fitmath{.86\linewidth}{v T_2(x_*)>2X+g=M-2e .}
\end{equation}
The first required inequality follows as \(M>3e\).
If \(\Gamma+m_0>g\) this follows at once.
When \(r>C\), we have \(\Gamma_2=C\ge g\),
\(\Gamma_1\ge g\), and \(m_0>0\) whenever
\(\Gamma=g\), by \(2\ell<e\). When \(r=C\), one has
\(\Gamma_1=g,\ \Gamma_2=2\ell\), and \(g<e/2\).
The latter follows from \(g\le e/2\) and the oddness of \(w\).
If \(2\ell\ge g\), use the same argument. If
\(0<2\ell<g\), then \(m_0=g\) since \(e-g>g\).
For \(r=C,\ \ell=0\) in \eqref{calc:127b} subtract the term with
representative \(d_H(q)\) as in \eqref{calc:157f}. On the smaller test
ideal \(v y>Z-(g+\eta)/2\) for small \(\eta>0\)
the first two factors are killed since their margins are
\(e,e-g>g\). The norm representative is valid there since
\(vT_1(y)>(M-e)/2-\eta/2\) and in fact
\(vT_1(y)>M/2-\eta/2\) by \(W=A,\ A=e+g\).
Thus \(x_*=d_H(q)/z_E\) up to order at least
\(X+(g+\eta)/2\). The displayed term has order at least
\(X+g/2\) and its second coefficient gains \(A-f\) on
products and \(A\) on their polars, as in \eqref{calc:148d}.
This gives \eqref{calc:158d}.

When \(r<C,\ I<e\), one has \(2\ell=r,\ \Gamma=I/2\)
since \(\Gamma_2=2C-r>r\). Now \(g>I/2\).
We use \eqref{calc:148g} with \(m=g-I/2+\eta\) for small \(\eta>0\).
Indeed \(e-r=I/2>g-I/2\), and the gain in \eqref{calc:127d}
is \(I>\max(g,\Gamma_0+g-I/2)\) by \(g<I\).
The approximant thus has second coefficient of order
strictly greater than \(2X+g\) by \eqref{calc:131c}, \eqref{calc:127d}.
The pure error gains \(m+\Gamma>g\), the polar gains \(W-e\)
and the positive change of argument. This proves \eqref{calc:158d}.

Finally \(r<C,\ I=e\) gives \(g=C,\ 2\ell=r,\ \Gamma=r\).
We use the representative of \eqref{calc:157f} with the approximation
\(r_d\in D\) of \eqref{calc:127f}. To justify it here take
\(m=g-r+\eta\) and test \(v y>Z-m/2\).
The first factor in \eqref{calc:127b} vanishes since \(e-r>m\).
The substitution of \(T_2(r_d y)\) has gain at least
\(\min(r+\min(C,e-r),2C-r)\ge g>\Gamma_0+m\).
For \(x=r_d y\) we have \(2v x>-A+e-r-m>-A\),
and \(2vT_1(x)>g-m\ge-\eta>-e\).
Likewise \(2vT_1(y)>M+g-m>M-e\).
Thus \eqref{calc:148h} retains exactly the two quadratic norm representatives
as in \eqref{calc:157f}. We obtain
\begin{equation*}
\fitmath{.987\linewidth}{v\big(L-r_d(d_1-d_H(1))-d_H(q)\big)\ge X-M+m/2 .}
\end{equation*}
Each approximant divided by \(z_E\) is a sum of products
from \(D,H\) of order at least \(X\), with second-minor gain
\(A-f>g\) and mutual polar gain \(A\).
The pure error gains \(m+r>g\), as required for \eqref{calc:158d}.

On \(v x\ge Y\), the same two required estimates on \(T_2\)
follow from \(2Y+\Gamma\ge M-2e+\ell\), with strict
improvement when \(\ell=0\) by \(A<2e\).
The source trace reaches \eqref{calc:131e} since \(Y+\ell\ge(D_0-A-f)/2\).
The ground scalar occurs only when \(M=4e\). Its second
coefficient has gain at least \(\min(\Gamma+e,2(W-e))\),
strictly above \(g\) since \(0<g<e\). Thus at both sets
of arguments it has order \(>M/2\). The norm expansion of
\eqref{calc:148a} now goes through. To make explicit the tight inequalities,
\(2X>(M-A)/2,\ 4X>M/2,\ 5X+W>M\) follow respectively
from \(M>A+2e,\ 3M>4(A+e),\ 3M>3A+5e\), using
\(A\le2e-3/4,\ M\ge4e-1/4\). Also
\(4X+2W-A>M,\ 4X+2W-e>M,\ 6X+W-e>M,\ 8X>M\)
follow from the same bounds. The test trace is ordinary by
\eqref{calc:158c} or the trace gain on \(Y\). Finally \(4Y+e>M\)
since \(2W-e\le2A<M\). The exact two changes of variables
in \eqref{calc:148a} give \eqref{calc:126d}.

\proofstep{2}{Precision of the norm and cubic terms}\hypertarget{proofstep:4308417}{} 

Write \(R_0=g-e/2\). If \(R_0<0\), then \(R_0\le-1/4\).
The norm term is one since \(4X+e-M=-2R_0-\epsilon>0\).
For the cubic put \(b_*=g-2\ell\). Its margin is at least
\((3m_0-b_*-\epsilon)/2.\)
Here \(m_0\ge b_*\) by \(2g<e\). If \(b_*>0\) then
\(b_*\ge1/4\), sufficient. For \(b_*=0,-1/4\) use
\(m_0\ge1/4\), by \(e-2g\ge1/2\) in the middle margin
of \eqref{calc:158c}. Smaller values suffice without improvement.
On the source presentation both supplements vanish directly
by \(M+e>2A+2f,\ M+e>A+3f\) and the original projection
in \eqref{calc:152c}.

If \(R_0>0\), then \(R_0\ge1/4,\ C>r,\ 2\ell=r\).
For \(I<e\) use \eqref{calc:127d}, for \(I=e\) use \eqref{calc:127f}.
We need the single approximation
\begin{equation}\label{calc:158e}
\fitmath{.86\linewidth}{v(x_*-d_1r_d/z_E)\ge X+p/2,\qquad
 p=\begin{cases}
    g-I/2&I<e,\\
    \max(g-r,R_0+1/4)&I=e .
   \end{cases}}
\end{equation}
In both cases \(p\ge R_0+1/4,\ p\ge g-r,\ p\le g\).
For \(I<e\) this was proved with a strict improvement above.
For \(I=e\), \(p\le e-r\) and \(\Gamma_0+p\le g\).
The same norm test with \(m=p\) gives \eqref{calc:158e} directly.
Indeed the two \(d_H\) terms retained earlier have order
after division by \(z_E\) at least \(M/2-e=X+g/2\).

The approximant itself has order at least \(X+1/8\)
by \(v d_1\ge-(A+f)/2\). The gain required for the fourth
norm relative to \(4X\) is \(2R_0+\epsilon\).
The pure change gains \(2p>2R_0+\epsilon\).
The degree-two change gains \(p+\Gamma+1/4\ge g+1/4\)
and each odd change gains strictly more than \(W-e\ge g\).
These suffice since \(g\ge2R_0+1/4\).
The square approximation to \(d\) has relative precision
at least \(g-r\) for \(I=e\) and \(I/2\) for \(I<e\),
by \eqref{calc:127f} and \eqref{calc:127d}. Its norm approximates \(d^2\)
to precision at least \(2R_0\) as in \eqref{calc:127a}, sufficient by
the extra \(4/8\) in the pure approximant. This gives exactly
the norm supplement.

For the cubic the required gain relative to \(3X\) is
\((g-r+\epsilon)/2\). The three changes gain at least
\(p/2+1/4,\ p+1/8,\ 3p/2\), respectively.
These are strict by \eqref{calc:158e}. In replacing \(r_d^2\) by \(d\)
there is the extra \(3/8\) from the approximant.
For \(I<e\) use \(I/2\ge g-r\), and for \(I=e\) use
the preceding square precision. The resulting phase is
\(\psi_E(-d_1^3d\,r_d/(3z_E^2))\). For \(I=e\) it and
the ground cubic are trivial by tracing with gain \(e\)
and \(M+e>A+3f\). For \(I<e\) the squared trace comparison
of \eqref{calc:125c} gains \(\Gamma_1+r=e\) in the shifted term.
Since \(g+1/4=A-f\le e\) and \(D_0>4f\), the comparison
at the original precision again proves equality, as in \eqref{calc:152c}.
There is no case \(R_0=0\) since \(w\) is odd.

This proves \eqref{calc:148i} with exactly the correction of Proposition~\ref{calc:131}.
The test quotient of \eqref{calc:155a} and formal identity give \eqref{calc:154a},
and \eqref{calc:154b} was verified above. Together with the other tests
this proves the full signed assertion of \eqref{calc:158a}.
\end{proof}

\begin{proposition}[Cancellation of the scalar second minor]\label{calcs:D3.14}
In the equal-increment comparison of \eqref{calc:157a}, one may omit
the additional inequality for a dominant scalar. The extra
arithmetic phase cancels against the same phase in the compact
expression. Consequently, over every finite dyadic field, the
equal-increment bijection of Proposition~\ref{calc:146h} preserves
all signed rank-one and rank-two tests and all scalar twists for
odd \(s>\max(12e,16e-w)\).
This includes quartic defining fields with no quadratic intermediate.
\end{proposition}
\begin{proof}
In the additional range the arithmetic endpoint \eqref{calc:154a}
and the analogous endpoint used with \eqref{calc:154h} each acquire
an extra phase. We identify this phase in the compact expression.
In particular the equal-increment primitive range
\(8b_0<3s+3w\) holds for the whole scalar orbit. We give the
missing computation for a ramified induced core before the cubic
variant.

Keep the notation and hypotheses of \eqref{calc:157a}, including \(s>12e\).
The only new case is
\begin{equation}\label{calc:159a}
\fitmath{.86\linewidth}{B>I,\quad M=k=h>t,\quad
          I\le g_0=4B-M<A=3I/2,\qquad g_0<B .}
\end{equation}
Here \(d_0=s/4\), \(z=\beta+q\), \(d=c+q\), \(z_E=z+c\).
Put \(X=M/2-B\), so \(4X+g_0=M\).
We use \(p=\Tr_{H/F} c\), \(n=N_{H/F}c\), and \eqref{calc:149b}.
Put
\begin{equation*}
\fitmath{.987\linewidth}{Q=z^2+pz+n=N_{E/D}z_E,\qquad
       W_0=\alpha z/Q,\qquad v W_0=M-2B=2X .}
\end{equation*}
In the notation of \eqref{calc:154b} this is its unit increment, denoted
here by \(W_0\) to reserve \(W\) for the trace gain.
The relative trace gain from \(E\) to \(D\) is
\(L_D=B-A/2\) and the absolute one is \(W=B+A/2\).
The sole uncancelled arithmetic phase in \eqref{calc:155e}--\eqref{calc:155f} now comes
from the last term of the ground fourth coefficient. Thus
on \(v x\ge X\),
\begin{equation}\label{calc:159b}
\fitmath{.86\linewidth}{\mathcal A(x)=\Psi(x)\psi_F(-qN_{H/F}T_2(x)).}
\end{equation}
On \(v y\ge V=(M-W)/2\) this extra phase is one, since
\(2V+I/2=M-B-I/4>M/2\), using \(M>3B\).
On \(v y>V\) all three traces are ordinary on the true
groups, so the additive representative \(\psi_E(-Ly)\) of
\(\Psi\) satisfies \eqref{calc:157e}. Let \(x_*=L/z_E\).

\proofstep{1}{Norm representative over the source}\hypertarget{proofstep:4313961}{} 

Choose \(L_\beta\) representing
\begin{equation*}
\fitmath{.987\linewidth}{\psi_E(L_\beta y)=\psi_D(\beta N_{E/D}y)
                   \quad(v y>(d_0-W)/2).}
\end{equation*}
The quadratic character of \(E/D\) is
\(\kappa\circ N_{D/F}\) and has break \(j_D=8L_D=4j-w\).
Take the norm-phase coefficient of \eqref{calc:130b} for \(E/D\),
normalizing the additive character on \(D\) by
\(\varpi^{-1}\), \(\varpi=\pi_D^w\), and using the coefficient
\(\varpi\beta\) of height \(s-w>j_D\). Thus
\(L_\beta=\varpi^{-1}d_{E/D}r_{\varpi\beta}\), with
\begin{equation}\label{calc:159c}
\fitmath{.86\linewidth}{\begin{aligned}
 vL_\beta&=-d_0/2-B,\\
 N_{E/D} L_\beta&=-\alpha\beta\,(1+O(B-I)),\\
 L_\beta^2/N_{E/D}L_\beta&=1+O(L_D).                          
 \end{aligned}}
\end{equation}
Here \(O(r)\) denotes an element of order at least \(r\). Indeed the test
ideal in the intrinsic valuation of \(E\) is
\(v_E y>s-w-j_D/2\), and
\(v_E L_\beta=-2w-j_D-(s-w)=-s-4j\).
In detail \eqref{calc:130b}
first gives the norm with \(\alpha\) replaced by
\(\varpi^{-1}(-N_{E/D}d_{E/D})\) and precision \(L_D\).
This replacement is a raw ordinary coefficient on order
\(>L_D\) by \eqref{calc:130c}. The ground coefficient \(\alpha\) itself
works on order \(>B-I/2\), since the trace of an increment
there is ordinary for \(\kappa\), and the second, third and
fourth terms have orders \(>2B\), by the gains \(I,A,0\).
Raw trace duality puts the difference of the two coefficients
in order \(\ge-A-B+I/2\), a relative gain \(B-I\).
The square comparison is the quadratic conjugation estimate.

Put \(Y=(M-A)/2\). Since
\(Y-(B-I)/2-V=I/8>0\), we may test \eqref{calc:157e} on
\(v y>Y-(B-I)/2\).
The \(d T_2\) term is killed because its raw margin before lowering
was \(B-I\) by the gain \(I/2\). Also
\(v T_1 y>M/2-B/2+I/2\), so the ground scalar norm at
\(T_1 y\) uses \(d_H(q)\) as in \eqref{calc:157f}. Consequently
\begin{equation}\label{calc:159d}
\fitmath{.86\linewidth}{x_*= \frac{L_\beta+d_H(q)}{z_E}+O(X+(B-I)/2),\qquad
                      v x_*\ge X .}
\end{equation}
This uses \(-W-Y=X-M\) in open-ideal duality and
\(v d_H(q)\ge-M/2-B\). The product is ordinary on
\(v y>Y\) by the proof in \eqref{calc:157a} and \(M-W-Y=X>0\) gives
the expected last grade. Since \(V-X=(B-A/2)/2>0\),
translation on \(v y>V\) localizes both integrals within
the residual lattice. The same two
coordinates as after \eqref{calc:157g}, now on the coset cut out by
\(v y\ge V\), give the extra factor in \eqref{calc:159b} at \(x_*\)
as the exact ratio of the joint integrals.

\proofstep{2}{Comparing the quartic term}\hypertarget{proofstep:4316521}{} 

Call an element a sum of products of order \(\ge u\) if it
is a convergent sum of products from \(D,H\), each of order
\(\ge u\). The geometric expansion of \(1/z_E\) has this
property for \(u=M\). Such a sum has second coefficient over
\(H\) of order \(\ge2u+A/2\), by the gain \(I\) on a
single product and the polar gain \(A/2\). In particular
this applies to \(d_H(q)/z_E\) at \(u=X\).
For the error in \eqref{calc:159d} the gain over \(2X\) is at least
\(B-I+I/2=B-I/2\). Both gains exceed \(g_0/2\), and the
same holds for polar terms. We obtain
\begin{equation*}
\fitmath{.987\linewidth}{T_2(x_*)\equiv T_2(L_\beta/z_E)
                         \pmod{v>2X+g_0/2}.}
\end{equation*}
Replacing a quadratic norm in \(H/F\) by a square costs a
relative gain \(B\), and replacing the square of a second
coefficient by the second coefficient of the square gains
\(e\ge B\). Both exceed \(g_0\), and the squared error above
is killed to the same precision. Hence
\begin{equation}\label{calc:159e}
\fitmath{.86\linewidth}{N_{H/F}T_2(x_*)\equiv T_2(L_\beta^2/z_E^2)
                              \pmod{v>4X+g_0}.}
\end{equation}
We justify each substitution in the latter expression.

\noindent\(\bullet\)\enspace Replace \(L_\beta^2\) by \(N_{E/D}L_\beta\). By \eqref{calc:159c}
  the change in the argument has order \(\ge2X+L_D\).
  Its polar term gains \(L_D+A/2=B\), and its pure term
  gains \(2L_D+I/2=2B-I>B\), over \(4X\).

\noindent\(\bullet\)\enspace Replace \(z_E^2\) by \(Q\). Their relative difference
  has order at least \(B\) by conjugation on \(H\), so this
  change too is negligible. The argument is now in \(D\).

\noindent\(\bullet\)\enspace Replace \(N_{E/D}L_\beta\) by \(-\alpha\beta\).
  Both arguments now belong to \(D\). The polar term gains
  \(B-I+A>B\) and the pure term gains \(2(B-I)+I>B\).
  This order of the two substitutions is useful because the
  ground trace and second coefficient gains on \(D\) are
  stronger than those on \(E/H\).

The sign drops in the second coefficient. Finally
\(\alpha\beta/Q=W_0-\alpha q/Q\). The polar difference gains
\(A>g_0\). For the pure term replace \(Q\) by \(z_E^2\) to
precision \(B\) as above. Then
\(T_2(\alpha q/z_E^2)=(\alpha q)^2 T_2(1/z_E^2)\).
Using the square of \(T_2(1/z_E)\) gains \(A\) over \(4X\)
by the product estimate, with error gaining \(e\).
Thus, since \(4X+g_0=M\),
\begin{equation}\label{calc:159f}
\fitmath{.86\linewidth}{N_{H/F}T_2(x_*)\equiv e_{2,D/F}(W_0)
                                 \pmod{v>M}.}
\end{equation}
\proofstep{3}{The signs in the two quotients}\hypertarget{proofstep:4319079}{} 

On the arithmetic side \eqref{calc:154a} is multiplied by exactly
\(\psi_F(-q e_{2,D/F}(W_0))\), by \eqref{calc:159b} and \eqref{calc:159f}.
Indeed \eqref{calc:157b} is one since \(M+B>4I\), and the test
quotient and the fourth power of the scalar standard endpoint
are unchanged. On the compact side the untwisted label is
ordinary at \(W_0\) by \eqref{calc:139d} and \(M+A>4B\).
For the scalar norm pullback the trace and second coefficient
are ordinary, since \(2X+A>M/2\) and \(4X+I>M/2\).
All higher terms have order \(>M\), since \(6X>M\).
Consequently the exact source unit value is
\(\Gamma(1+W_0)=\psi_D(zW_0)\psi_F(q e_{2,D/F}(W_0)).\)
In the proof of Lemma~\ref{calcs:D3.8} the source value enters
only through the inverse of \(\Gamma(1+W_0)\) in \eqref{calc:149d}.
Thus the test calculation changes the compact root by
\(\psi_F(-q e_{2,D/F}(W_0))\) relative to the ordinary
differential. This is exactly the arithmetic multiplier, whether
or not it is trivial.

For the cubic variant \eqref{calc:154h} use the scaled orders over the tame
cubic and write \(\alpha\) for a linearizer of its quadratic
character \(\kappa\). The same conclusion applies with
\(\Delta p=\alpha+O(-3j/4)\) by the determinant comparison
of Proposition~\ref{calcs:D1.52} and \(v(\Delta n/n)>3j/4\). Here \(k=M=3j/2+\delta\).
Writing \(W_{\rm cub}\) for the increment called \(W\) in \eqref{calc:154h},
the difference \(W_{\rm cub}-W_0\) has order at least
\(2X+B/2\), since \(v(\Delta n/Q)>3j/4+2\delta\).
Its pure second coefficient gains \(B+I\) over \(4X\)
and its polar gains \(B/2+A\), both \(>g_0\).
Consequently
\(v(e_{2,DK/K}(W_{\rm cub})-e_{2,DK/K}(W_0))>M\)
over the tame cubic \(K\). The proof of Lemma~\ref{calcs:D3.9}
uses \eqref{calc:154i} on the embedded unit and the inverse source
value on \(1+W_{\rm cub}\). The latter introduces the same
negative phase as the arithmetic integral over \(K\).
The norm variation in \eqref{calc:154j} and the odd descent are unchanged.

\proofstep{4}{Full signed comparison for equal increments}\hypertarget{proofstep:4320696}{} 

Use the division into cases from the proof of \eqref{calc:157i}.
For a least-break ramified induction use Proposition~\ref{calcs:D3.6}, and for
a primitive core of Swan conductor \(b_0\) use \eqref{calc:153a}.
This leaves only \(k\le2j\) and \(3j\le b<4j\), with \(j=b_0/3\)
and \(b=b_0\) in the primitive calculation before scaling. In both
cases \(j\le2e\). For odd \(s\) the two bounds in the statement give
\begin{equation}\label{calc:159g}
\fitmath{.86\linewidth}{k\ge s/4>3e\ge3j/2,\qquad
 M+A\ge(s+w)/4>4e\ge2j.}
\end{equation}
Thus \eqref{calc:157a} with the cancellation
just proved applies, including the descent of \eqref{calc:154i} in the
primitive case. The scalar and unramified comparisons are
already in Proposition~\ref{calcs:D2.28}. At \(s=16e-1,\ w=1\), use the preceding
midpoint reduction at the end of Proposition~\ref{calcs:D3.12}.
\end{proof}

\subsection{Strict pairs and the cubic displacement}

\begin{proposition}[Strict pairs one grade beyond the different bound]\label{calcs:D3.15}
The full signed comparison holds for the strict closest-pair tower
with
\begin{equation}\label{calc:160a}
\fitmath{.86\linewidth}{s=16e-1,\qquad i=2e,\qquad b'=4e-1,\qquad w=8e-1.}
\end{equation}
The forward calculation at a fixed arithmetic coefficient determines
the compact class. The relative rank-two block supplies the inverse
and the choice of fields.
\end{proposition}
\begin{proof}
Since the different exceeds \(2\lfloor s/4\rfloor\), we use only
the forward calculation of Proposition~\ref{calc:131}.

\proofstep{1}{The arithmetic line and its compact coefficient}\hypertarget{proofstep:4322737}{} 

We use the enhanced block \eqref{calc:137b} with first field \(R\). Its rank-two
Weil representation over \(R\) has odd Swan \(S=s-2i=12e-1\).
It cannot be primitive by \eqref{calc:140b}, since \(b'<S/3\).
An inducing quadratic over \(R\) of least break \(l_A\)
has \(l_A\le S/3\) by the least-break argument. Hence
\(l_A\le4e-1,\ S>3l_A\), and \eqref{calc:134b} gives \(l_A=b'\).
Thus the quartic arithmetic field \(D\) has the stated
different and increments. The same argument applies after
any lower scalar move, since the relative compact field and
break are preserved by the lower shift of \eqref{calc:133a}, Proposition~\ref{calcs:D2.16}.
Choose a true arithmetic coefficient \(\beta\) of the line
\(\theta\) over \(D\). In \eqref{calc:134c} we now have
\begin{equation}\label{calc:160b}
\fitmath{.86\linewidth}{n=8e,\qquad
            D_*=\min(S-2l_A,2\lfloor S/4\rfloor+2)
                     =4e+1>2i=n-2i .}
\end{equation}
Indeed the proof of the polynomial estimate uses just \eqref{calc:134b}
and this numerical inequality. Evaluating the conjugate pair
of relative factors therefore gives absolute weight at least
\(4+D_*+2i>4+n\). This puts the compact class at the arithmetic coefficient by the power-basis transport in \eqref{calc:134a}.
The relative fields need not have been identified.

\proofstep{2}{Forward correction at the boundary}\hypertarget{proofstep:4324097}{} 

Put \(K=4e-1,\ G=w-K=4e,\ H_0=6e-1,\ \alpha=2e\).
The two equalities at the boundary are \(w=2G-1\) and
\(v_D(2)=G\). The distance bound still gives \eqref{calc:131b} since
\(v_D(6a^2)=2+G\) and \(\max b_{ij}=K\). Both inequalities
in \eqref{calc:131c} hold. On individual basis elements the argument there
only uses \(v_D(2)\ge G\), including the term \(2\pi p_2\)
at \(a\). For the second bound the polar terms involve two
distinct basis orders, hence their sum of orders exceeds twice
the smaller one by at least one. This supplies exactly the
grade missing in \(w=2G-1\). Equivalently the preliminary bound
\(2v_D x+4+2G-1\) rounds up because the output lies in \(F\).
We make no strict-gain assertion for the first inequality,
as \(E(1)=6\). Likewise the cross term of \(E(Ay+Ba^2 y)\)
in \eqref{calc:131d} has two distinct input grades, differing by at
least two. Its polar gain \(w\) suffices. The digit-square
and norm estimates of \eqref{calc:122g} work with \(G=4e\).
This proves \eqref{calc:131c}--\eqref{calc:131d} in the required form.

At \(N=s\) the four grades of \eqref{calc:131e}, \eqref{calc:122a} are
\((I_s,L_s,J_s,L'_s)=(6e,2e+1,4e+1,4e).\)
At \(N=4h>s\) they are
\((2h-2e+1,2h-6e+1,2h-4e+1,2h-4e+1)\).
In both cases \(2L_N\ge J_N,\ 4L_N>N/2,\ 4L_N+w>N\),
\(2L_N+L'_N+w>N,\ 2L_N+G>N/2,\ 3L_N+w+G>N\),
\(2L_N+2L'_N+G>N,\ 4L'_N>N\).
Thus the stationary phase and the two Fourier identities
in Proposition~\ref{calc:131} apply. In \eqref{calc:131f} the comparison grade \(2h-G+1\)
is exactly \(J_{4h}\). The norm changes gain at least
\(4\alpha\), and the two precisions of \eqref{calc:122h} are positive
by \(N-3h-K>0,\ N/2-2K>0\). The projection \eqref{calc:122i} uses
\(G\le4e\), and \(s-4H_0+w=2>0\).

The odd-increment estimate is at least \(v-2K\) in grade
\(v\). On ground units one can use directly
\(\Delta_{D/F}=\omega_{D/R}|_{F^\times}\) by induction of
the permutation representation in the tower. It kills
\(U_F^{2e}\), since its image in \(R\) has grade at least
\(4e>b'\). Thus \eqref{calc:107q} and the proof through \eqref{calc:131g} give
the full correction with
\begin{equation}\label{calc:160c}
\fitmath{.86\linewidth}{M_\beta(\theta)|_{U_D^{8e-1}}=1 .}
\end{equation}
In particular \(\theta/M_\beta(\theta)\) is an ordinary
compact label at grade \(n\). It has precisely the required
central character and scalar factors, so by \eqref{calc:160b} and compact
separation this is the label of the block inverse Proposition~\ref{calcs:D2.16}.
No assertion on inversion for arbitrary prescribed discrepancies
outside Proposition~\ref{calc:131a} has entered the proof.

\proofstep{3}{The ramified tests}\hypertarget{proofstep:4326724}{} 

Let \(j\) be a least inducing break of the test, \(B=j/2\)
and \(b\ge3j\) the odd core Swan. Put
\begin{equation*}
\fitmath{.987\linewidth}{D_0=4e-1/4,\quad M=\max(D_0,b/2,h),\quad
       I=e,\quad C=f=e-1/4,\quad A=2e-1/4 .}
\end{equation*}
Keep the genuine source coefficient and \eqref{calc:160c} at every step.
We distinguish which bound on the centre to use.

\noindent\(\bullet\)\enspace If \(j<2e\), use \eqref{calc:148a} with the auxiliary real number
  \(f'=e-1/8\) in place of \(f\) in the joint estimates only.
  Then \(A=2f',\ C\le f',\ B\le e-1/2<f',\ M>4f'\).
  The source minor gains \(A-f=e>A-f'\), and the bound for
  \(d_1\) is stronger than the one needed. In \eqref{calc:148b}
  \(r=B/2<C,\ \ell=B/4\ge1/8,\ \Gamma=e-B/2\),
  \(\Gamma-\Gamma_0=1/8\). The centre and the residual
  lattice therefore reach the original group, since
  \((M-A-f')/2+\ell\ge(D_0-A-f)/2\). In the last comparison
  of \eqref{calc:148a} one has \(R_0=f'-B/2>0,\ \Gamma_1+r=e=A-f\).
  Hence the squared trace comparison keeps the original
  precision \(A-f\), and \(D_0+A-f>A+3f\).
  The fourth norm needs only \(M>4f'\). This proves \eqref{calc:148i}
  and its signed consequence without changing the scalar
  prescription.

\noindent\(\bullet\)\enspace If \(j=2e,\ M>4e\), use \eqref{calc:152b}--\eqref{calc:152c} with estimation
  parameter \(B=e\). In the joint estimates \(A\le2B\),
  \(C<B\), and \(M-D_0\ge3/4>B-f\). For the projection
  \(e=A-f\) still suffices. This gives the ramified induction
  case of Proposition~\ref{calcs:D3.6} here as well.

\noindent\(\bullet\)\enspace Suppose \(j=2e,\ M\le4e\). Then \(3j\le b<4j\), and we
  are in \eqref{calc:158b} with \(g=A-e=e-1/4=C,\ I=e,\ r\le e/2<C\).
  In \eqref{calc:158c} we have \(2\ell=r,\ \Gamma=r,\ \Gamma_0=r-1/4\).
  Thus \(m_0=1/4\), and for \(X=(M-A-e)/2,\ Y=(M-W)/2\)
  we have
\begin{equation}\label{calc:160d}
\fitmath{.86\linewidth}{v x_*\ge X+1/8,\qquad Y\ge X+1/8 .}
\end{equation}
The proof of \eqref{calc:158d} with \(m=g-r+\eta\), \(0<\eta<1/4\),
  still works since \(e-r>m\), \(g>\Gamma_0+m\), and
  the gain of the minor on products is \(A-f=e>g\).
  In the estimates for localization take \(X+1/8\) at
  both sets of arguments. Indeed at \(M=D_0\) one
  only has \(2X=(M-A)/2\), and \(4X+2W-A\) and \(6X+W-e\)
  can equal \(M\) when \(\ell=0\). The extra \(1/8\)
  makes all three strict. The other bounds of \eqref{calc:158a} follow
  from \(4X>M/2,\ 5X+W>M,\ 4X+2W-e>M,\ 8X>M\) and
  \(2A<M\). The source trace reaches \(L_s\) by \eqref{calc:160d}.
  For \eqref{calc:158e} use \(R_0=e/2-1/4>0\) and
  \(p=\max(g-r,e/2)\le e-r\). In particular
  \(p\ge R_0+1/4,\ g=2R_0+1/4,\ \Gamma_0+p\le g\).
  The norm and cubic estimates of \eqref{calc:158e} now apply at
  their stated precisions, including \(M+e>A+3f\).
  This proves \eqref{calc:154a}. Equation \eqref{calc:160c} gives \eqref{calc:154b} at
  \(4(k-j)\ge8e-1\), and for the dominating scalar \(k=4e\)
  the ordinary norm law there follows from \eqref{calc:139c}.
  This proves equality also in the last range.

Primitive quadratic tests are covered by \eqref{calc:153a}, and the
remaining tests by Proposition~\ref{calc:146h} and multiplicativity. This proves
\eqref{calc:160a}. Combining it with \eqref{calc:158a} and \eqref{calc:159g}, including the
separate different-four result, leaves only the relative
compact break \(b'=4e\) at \(s=16e-1\).
\end{proof}

\begin{lemma}[The cubic displacement at maximal relative break]\label{calcs:D3.16}
In the enhanced block of Proposition~\ref{calcs:D2.16} at \(s=16e-1\) and
relative compact break \(b'=4e\), the relative Weil block is primitive
if \(i=2e\), and is induced from a ramified quadratic \(D/R\)
of break \(4e\) if \(i<2e\). In the latter case let
\(P(X)=N_{D/F}(X-\beta)\) for a true arithmetic coefficient \(\beta\).
The discriminant-character coefficient \(a\) constructed below
satisfies
\begin{equation}\label{calc:161a}
\fitmath{.86\linewidth}{v_Fa=-2e,\qquad
   \Delta_{D/F}(1+x)=\psi_F(ax)\quad(v_Fx>e).}
\end{equation}
The genuine compact quartic admits a coefficient \(\gamma\)
with polynomial
\begin{equation}\label{calc:161b}
\fitmath{.86\linewidth}{P_*(X)=P(X)-aX^3.}
\end{equation}
The corresponding change in the test factor is exactly
\eqref{calc:161d}. This reduces the signed comparison to transport of
the source label at a quadratic argument.
\end{lemma}
\begin{proof}
Let \(s=16e-1,\ n=(s+1)/2=8e\) and use the enhanced block
of Proposition~\ref{calcs:D2.16} over \(R/F\) with first break \(i\) and relative
compact break \(b'=4e\). The two possibilities below exhaust
this family.

\noindent\(\bullet\)\enspace If \(i=2e\), the relative Weil block is primitive. Indeed
  \(S=s-2i=12e-1\), and an inducing quadratic of least break
  would have \(l_A\le S/3\), hence \(l_A\le4e-1\) and
  \(3l_A<S\). The rank-two comparison \eqref{calc:134b} would give
  \(b'=l_A\).

\noindent\(\bullet\)\enspace If \(i<2e\), the relative block is induced from a character
  of a ramified quadratic \(D/R\) of break \(4e\).
  Indeed \(12e<S=16e-1-2i<16e\), so \eqref{calc:129a} over \(R\)
  excludes a primitive block and \eqref{calc:134b} gives \(l_A=b'\)
  for a least-break induction. The residue-degree formula
  excludes an unramified induction.

We now treat the second possibility. The arithmetic quartic
has \(w=4e+2i\). Choose a true ordinary coefficient \(\beta\)
for the inducing line \(\theta\) on \(D\), so
\(v_D\beta=-s\). Set
\begin{equation*}
\fitmath{.987\linewidth}{P(X)=N_{D/F}(X-\beta),\qquad
 \delta=\pi_R^{-i}\alpha_R,\qquad a=\Tr_{R/F}\delta ,}
\end{equation*}
where \(\alpha_R\) is an ordinary coefficient of
\(\omega_{D/R}\) for the conductor-one character
\(\psi_R(\pi_R^{-i}\cdot)\), using raw traces otherwise.
Then \(v_R\delta=-4e-i\). The first equality of \eqref{calc:161a}
is exact because the trace ideal at grade \(-4e-i\) maps onto
grade \(-2e\), and the next
ideal maps into grade \(1-2e\). The two successive residue
spaces are one-dimensional. The second assertion follows
from \(\Delta_{D/F}=\omega_{D/R}|_{F^\times}\).

\proofstep{1}{The single displaced coefficient}\hypertarget{proofstep:4332710}{} 

To obtain \eqref{calc:161b}, write the relative arithmetic polynomial
\(X^2-pX+u\) in raw units. Apply \eqref{calc:149b} over \(R\) to
the relative rank-two correspondence since \(3l_A<S<4l_A\).
After undoing the normalization, the compact relative polynomial
may be taken to be \(X^2-(p+\delta)X+u\). Its absolute norm
is the polynomial of the enhanced block inverse by Proposition~\ref{calcs:D2.16}.
Write \(\bar{\cdot}\) for conjugation on \(R\). Subtracting \(P\)
gives exactly
\begin{equation}\label{calc:161c}
\fitmath{.86\linewidth}{-aX^3+
       \big(\Tr_{R/F}(\delta\bar p)+N_{R/F}\delta\big)X^2
                  -\Tr_{R/F}(\delta\bar u)X .}
\end{equation}
Measure an \(X^m\)-coefficient \(c_m\) by its excess
\(4v_F c_m+(4-m)s\). Since \(v_Rp\ge-6e+1,\ v_Ru=-s\),
the trace in degree two has order at least \(-5e+1\)
and the norm at least \(-6e+1\). The trace in degree one
has order at least \(-10e+1\). Thus those excesses are at
least \(n+2,n+1\), respectively. The cubic excess is exactly
\(s-8e=n-1\). The power-basis transport of \eqref{calc:116b} removes
the two deeper coefficients. Explicitly \(s\equiv-1\bmod4\),
so scaling the root by \(\pi_F^{4e}\) makes a uniformizer
and the two changes have weight at least \(4+n\). The
polynomial stays Eisenstein. Its different is unchanged since
\(n-1>w\). This proves \eqref{calc:161b}, and accounts for the loss in
\eqref{calc:134c} by the trace of the quadratic determinant character.
We write \(\Lambda_*\) for the compact label at \(\gamma\).
No transport of this label to the arithmetic field is presumed.

\proofstep{2}{Exact effect on the test polynomial}\hypertarget{proofstep:4334521}{} 

We use the genuine compact quadratic test field \(H_N\),
coefficient \(c_N\), label \(\lambda_N\) of an odd core of depth
\(t=b/2\). Write \(d=c_N+q\) after the scalar moves of \eqref{calc:149a},
where \(q=0\) or the scalar \(\chi\) has coefficient \(q\)
of height \(h>\max(t,s/4)\). Put \(\chi=1\) in the former
case. Define
\begin{equation*}
\fitmath{.987\linewidth}{M=\max(s/4,-v_F d),\qquad
  X_d=\frac{a d^3}{P(-d)},\qquad
                  \eta_N=\lambda_N(\chi\circ N_{H_N/F}).}
\end{equation*}
Then
\begin{equation}\label{calc:161d}
\fitmath{.86\linewidth}{\frac{\eta_N(P_*(-d))}{\eta_N(P(-d))}
    =\psi_{H_N}(d X_d)
         \begin{cases}
           \psi_F(a^2/q)&q\ne0,\ h=4e,\\
           1&\text{otherwise}.
         \end{cases}}
\end{equation}
In fact the polynomial ratio is \(1+X_d\) with
\(v_F X_d=M-2e+3(M+v_Fd)\). This is \(>t/2\).
For \(q=0,\ t<s/4\) use \(s/4-t\ge1/4\), and for
\(q=0,\ t>s/4\) use \(t\ge4e+1/2\). In the scalar case
\(M=h\ge4e>0,\ t<h\), giving the same strict bound.
The compact test label is therefore ordinary. For the scalar,
the trace of \(X_d\) has order \(>h/2\) by positive trace
gain, and its norm has order \(2h-4e\), greater than \(h\)
unless \(h=4e\). At equality \(X_d/(a/q)\) is a principal
unit since \(d/q\) and \(P(-d)/d^4\) are. Thus
\(qN_{H_N/F}X_d\equiv a^2/q\bmod\pp_F\),
proving the formula.

In the compact expression \eqref{calc:149d} the scalar portion of the
source norm can indeed be included in \(\eta_N\) by norm
transitivity. The test argument is \(P_*(-d)\) with
the unchanged divisor \(c_N^4\) in the upper case. The
additive numerator changes by \(\psi_F(2a)\) because the
source trace increases by \(a\). Thus the effect of \eqref{calc:161b}
in the numerator and test factors is explicit. The source
label at the quadratic polynomial in \(\gamma\) is still
required. This is a reduction of the signed comparison.
\end{proof}

\begin{lemma}[The scalar endpoint for a cubic displacement]\label{calcs:D3.17}
Assume \(i<2e\), \(b'=4e\), and \(s=16e-1\), with the arithmetic
and compact coefficients of \eqref{calc:161a}--\eqref{calc:161b}.
For every scalar coefficient \(t\), their label ratio is
\begin{equation}\label{calc:162a}
\fitmath{.86\linewidth}{\frac{\theta(\beta+t)}{\Lambda_*(\gamma+t)}
 =r_0(\beta+t)\delta_0(t)
   \psi_F\!\left(-a+\frac{at^4}{P(-t)}\right),}
\end{equation}
where \(r_0\) is the formal arithmetic prescription of \eqref{calc:107c}
with the quadratic correction of \eqref{calc:122c}, and \(\delta_0(t)\)
is the correction of \eqref{calc:122h} at the coefficient \(d_1\)
of \eqref{calc:131f}. On ground elements the ratio is \(\Delta_{D/F}\).
\end{lemma}
\begin{proof}
Put \(h=-v_Ft\), \(G=2i\) and \(H_0=4e+i\). We also use \(v_D\)
for the extended order \(4v_F\) over other fields. Here \(i\) is
odd by the quadratic break rule. The last phase of \eqref{calc:162a}
includes the change of the additive trace.

\proofstep{1}{The residual scalar character}\hypertarget{proofstep:4338019}{} 

We use \eqref{calc:131e}--\eqref{calc:131f} with \(K=4e,\ w=4e+2i\).
The estimates \eqref{calc:131c}--\eqref{calc:131d} hold since \(v_D2\ge G,\ w>2G\)
and the largest increment is \(4e\). Put \(N=\max(s,4h)\).
At \(N=s,16e\) we have
\(L=4e-i,\qquad L'=6e-i,\qquad J_s=L',\qquad J_{16e}=L'+1 .\)
At \(N=4h\ge16e\) add \(2(h-4e)\) to the grades at \(16e\).
The ordinary calculation at \(I_N\) is unchanged. At \(N=16e\)
the margins of \(2L\ge J_N,\ 4L+w>N,\ 2L+L'+w>N\)
are \(2e-i-1,\ 4e-2i,\ 2e-i\), respectively.
Also \(3L+w+G-N=i>0,\ 4L>N/2,\ L+w>N/2\).
At \(N=s\) these bounds suffice as well, and they persist
with increasing \(h\). The two tighter norm-difference margins
\(2L+2L'+G-N,\ 4L'-N\) are at least \(4e-2i,\ 8e-4i\).
Thus the sole change to \eqref{calc:122d} occurs at \(h=4e\), where
\(2L+G=N/2\). Writing \(E(x)=e_{2,D/F}(x)\), retain
\begin{equation}\label{calc:162b}
\fitmath{.86\linewidth}{Q_\chi(E(x))=\psi_F(tE(x))/\chi(1+E(x))}
\end{equation}
for the scalar \(\chi\) with coefficient \(t\).
Every other norm increment has grade \(>N/2\), so multiplication
by the omitted denominators does not affect this identity.
The extra factor is constant on \(L'\)-cosets since
\(E(x+y)-E(x)\) has grade at least
\(\min(2L'+G,L+L'+w)\ge12e\) there. Indeed if \(v_Fy\ge2e\) and \(v_Fu>2e\), then
\[
 \frac{Q_\chi(y+u)}{Q_\chi(y)}
    =\frac{\psi_F(tu)}{\chi(1+u/(1+y))}
    =\psi_F(tuy/(1+y))=1.
\]
Thus the quotient in \eqref{calc:162b} depends only on the
residue in grade \(2e\) over \(F\).
Consequently \eqref{calc:122f} holds with \(d(t)\) of \eqref{calc:131f} and exactly
the extra term \eqref{calc:162b} at \(x_t=d(t)/(\beta+t)\) when \(h=4e\).

At this height we claim
\begin{equation}\label{calc:162c}
\fitmath{.86\linewidth}{E(x_t)\equiv a/t\equiv at^3/P(-t)
                                      \pmod{\pp_F^{2e+1}} .}
\end{equation}
In fact on grade \(J_{16e}=6e-i+1\) the identity
\(E(y)=\Tr_{R/F}N_{D/R}y+                  N_{R/F}\Tr_{D/R}y\)
reduces the required additive representative to that of
\(\psi_R(tN_{D/R}y)\), since the relative trace has \(R\)-grade
\(>4e\). Set \(c=\pi_R^i t\), of height \(8e-i>4e\).
By \eqref{calc:130b}--\eqref{calc:130c} over \(R\) we can choose
\(d^*=\pi_R^{-i}d_{D/R}r_c\) representing the latter character,
with
\begin{equation*}
\fitmath{.987\linewidth}{v_Dd^*=-12e-i,\qquad
       N_{D/R}d^*\in-\delta t\,U_R^{2e} .}
\end{equation*}
Here \(d_{D/R}\) is the norm representative at one for
the normalized character. Duality gives
\(v_D(d(t)-d^*)\ge-10e-i\). This preserves the stated norm
precision by the relative trace gain \(4e\) in \(D\)-grades.
Also \(v_R\Tr_{D/R} d(t)\ge \lceil(-8e-i)/2\rceil>-6e\). Hence
\(E(d(t))\equiv-at\equiv at\bmod\pp_F^{1-6e}\).
Replacing \(d(t)/t\) by \(x_t\) costs a relative grade one
in \(D\), and the pure and polar gains \(G,w\) make the
change in \(E\) have grade \(>8e\). This proves \eqref{calc:162c}.

The ratio of the two scalar norm arguments is \(1+X_t\) with
\(X_t=at^3/P(-t)\). For \(h<4e\) it has
\(v_F X_t=s-3h-2e>h/2\), and for \(h>4e\) it has
\(v_F X_t=h-2e>h/2\). At equality \eqref{calc:162c} gives exactly
\begin{equation}\label{calc:162d}
\fitmath{.86\linewidth}{\chi(1+X_t)\,Q_\chi(E(x_t))=\psi_F(tX_t).}
\end{equation}
Thus the same linear phase results for every positive height.
Nonpositive heights use the trivial unit contribution as in
\eqref{calc:107c}. At zero shift the scalar norm ratio is one.

\proofstep{2}{The two supplements at their limiting precision}\hypertarget{proofstep:4341388}{} 

For \(h\ne4e\), \(N-3h-4e>0\) and \(2N-6h-8e>0\)
give \eqref{calc:122h} by \eqref{calc:131f}, with \(\alpha=i\).
At \(h=4e\) both bounds are zero. Let \(u=\pi_F^{4e}\beta\)
and take \(r_t=A+B u^2\) in the digits of \(\pi=-N_Du\)
as in \eqref{calc:122g}. Since \(h\) is even, \(v_D(Bu^2)\ge-2h+2\).
Thus the last inequality of \eqref{calc:131d} is strict. Indeed the
\(A^2+\pi B^2-t\) term uses \(4e>G\), the \(B^2\) term
gains four additional grades, and the polar has \(w>2G\).
Likewise \(v_D(N_Dr_t/t^2-1)>2G\) by \eqref{calc:122g}, since
\(p_2 AB/t\) gains at least \(G+2\) and \(4e>G\).
Test the representative difference on grade \(2h-G\),
which is at least \(J_{4h}\). This gives
\(v_D(d(t)-r_t d_1)\ge-2h-H_0+i+1 .\)
In the norm expansion all four changes now gain strictly
more than \(4i\), and the cube approximation gains strictly
more than \(i\). This proves \eqref{calc:122h} also at equality.
Inserting \eqref{calc:162d}, the unchanged scalar reference of \eqref{calc:107c}
and the trace change \(\Tr\gamma- \Tr\beta=a\) proves \eqref{calc:162a} by scalar matching.

\proofstep{3}{Relations on the arithmetic field}\hypertarget{proofstep:4342557}{} 

The product \(r_0\delta_0\) defines a character \(\mu\) of
\(D^\times\) by itself, with ground restriction \(\Delta_{D/F}\).
The norm supplement uses \(s-4H_0+w=4e-2i-1>0\)
as in \eqref{calc:118b}. For the cubic sum \(S\) of \eqref{calc:122i} on an
input in \(U_D^G\) the projection gives \(v_D S\ge8e+i\).
This bound is strict. Each summand has grade at least \(8e\)
and agrees to relative grade \(G\) with an element of \(F+Fu^2\).
Indeed replace \((\beta+t)^{-2}\) by
\((\beta^2+t^2)/(b_4+t^4)\) with \(b_4\) as in \eqref{calc:122i},
use \(\beta\in Fu\) and reduce \(u^4\) to \(\pi\).
The error grade is at least \(8e+2i\), and the subspace
has only even orders, whereas \(8e+i\) is odd. Therefore
\(v_D(d_1^3 S)+w>0\). This proves the exact cubic relations
and triviality on \(U_D^G\). For \(r_0\) use \eqref{calc:107e}--\eqref{calc:107o}
and the formal-offset proof of \eqref{calc:114c}. Continuity and generation
follow from \eqref{calc:118c} and \eqref{calc:107q} on sufficiently deep units.
This argument constructs \(\mu\) independently of the displaced
label, and does not require \(\mu\) to kill \(U_D^{8e}\).
\end{proof}

\subsection{Transport of the quadratic coefficient}

\begin{lemma}[Quadratic transport and the remaining scalar phase]\label{calcs:D3.18}
In the situation of \eqref{calc:161a}--\eqref{calc:162a} with
\(i<2e\), set \(\Lambda_0=\theta/\mu\). For the genuine compact
test polynomial \(Q(X)=N_{H_N/F}(X+d)\), the transport formula
\eqref{calc:163a} holds on the two fields. Let \(N_0\) denote the
result of replacing the compact source data in \eqref{calc:149d}
by \(P,\beta,\Lambda_0\), keeping the scalar norm pullback, the
test and the reference factors fixed. Then \(N_{\rm compact}/N_0\)
is given by \eqref{calc:163d}. The only possible residual phase
occurs when \(q\ne0\) and \(h=4e\). The joint arithmetic comparison
still requires a separate calculation with this factor.
\end{lemma}
\begin{proof}
The auxiliary character \(\Lambda_0\) on \(D\) need not be assumed
ordinary on the compact quartic grade \(n=8e\). Denote the roots
of \(Q\) by \(-d,-\bar d\) as in \eqref{calc:161d}. We first prove
\begin{equation}\label{calc:163a}
\fitmath{.86\linewidth}{\frac{\Lambda_0(Q(\beta))}{\Lambda_*(Q(\gamma))}
       =\psi_D\left(-\frac{a\beta^4}{P'(\beta)}
                                      \frac{Q'(\beta)}{Q(\beta)}\right)
       =\psi_F(-2a)\psi_{H_N}(dX_d).}
\end{equation}
This is a transport formula on the two fields.

For a ground shift \(t\), partial fractions applied to \(X^4/P(X)\)
at \(-t\) give
\begin{equation*}
\fitmath{.987\linewidth}{1-\frac{t^4}{P(-t)}
       =\Tr_{D/F}
                  \frac{\beta^4}{P'(\beta)(\beta+t)} .}
\end{equation*}
Therefore the first equality of \eqref{calc:163a} with \(Q\) replaced by
any signed product \(f\) of ground linear factors and a ground
multiple follows from \eqref{calc:162a}, including the equal restrictions
of the two labels on \(F^\times\). The same partial fractions
over \(H_N\) give the second equality in \eqref{calc:163a}.

\proofstep{1}{The two grades in the rational presentation}\hypertarget{proofstep:4345736}{} 

Give \(X\) weight \(-s\) in quartic grades. Divide \(Q\) by
its leading monomial \(L\), which is either \(X^2\) or the
constant \(N_{H_N/F}d\). The coefficients of \(Q/L-1\) all
have weighted grade at least two. Indeed each nonconstant
increment in the two normalized linear factors has grade at
least one. The degree-one sum is a trace with positive gain,
and the product gains twice the minimum.

By \eqref{calc:107q} and generation on the two lines choose \(f\) as
\(L\) times a ground unit and a signed product of principal
units \(1+uX,\ 1+v/X\), with \(f(\beta)=Q(\beta)\).
Indeed first match to the finite cutoff in \eqref{calc:107p} and use
that identity to express the deep remainder exactly by
units on the first line.
Writing \(\operatorname{wt}\) for the weighted grade, we have
\begin{equation}\label{calc:163b}
\fitmath{.86\linewidth}{\operatorname{wt}(f/Q-1)\ge2.}
\end{equation}
The ground unit is one modulo the maximal ideal. Because
\(-s\equiv1\bmod4\), the only possible contribution of grade
one is a multiple of \(X\) from the first line. It must
vanish in that grade by evaluation at \(\beta\). This proves
\eqref{calc:163b} also after clearing denominators of weight zero.

Write \(f/Q-1=B/C\) with polynomials, clearing any powers of
\(X\) by a common monomial and keeping \(C\) with a unique
dominant monomial. Since \(B(\beta)=0\) write \(B=P U_0\).
The weighted Gauss valuation is multiplicative, and \(P\) and
\(X^4\) have the same weight. Thus \(J(X)=X^4 U_0(X)/C(X)\)
also has weighted grade at least two.

At \(\gamma\) we have \(P(\gamma)=a\gamma^3\), so the
relative error \(f(\gamma)/Q(\gamma)-1\) has grade at least
\(n-1+2>n\). Hence the true ordinary law gives
\begin{equation}\label{calc:163c}
\fitmath{.86\linewidth}{\Lambda_*\big(f(\gamma)/Q(\gamma)\big)
     =\psi_{D_*}(aJ(\gamma))=\psi_D(aJ(\beta)).}
\end{equation}
For the last equality use the power-basis multiplication
matrices with the four basis weights. The two companion
matrices differ by excess \(n-1\) by \eqref{calc:161b}. Evaluation
of a polynomial of weighted grade \(v\) therefore changes
its matrix by grade at least \(v+n-1\). For \(C^{-1}\) use
the inverse difference identity, since \(C\) has its
predicted valuation in either field. The trace change for
\(J\) has grade \(\ge2+n-1>8e=-v_Da\). This proves \eqref{calc:163c}
uniformly in the chosen product.

Finally logarithmic differentiation at \(\beta\) gives
\begin{equation*}
\fitmath{.987\linewidth}{\frac{\beta^4}{P'(\beta)}
        \left(\frac{f'(\beta)}{f(\beta)}
                         -\frac{Q'(\beta)}{Q(\beta)}\right)
     = J(\beta).}
\end{equation*}
Thus \eqref{calc:163c} cancels exactly the difference of
the two logarithmic derivative phases.
This proves \eqref{calc:163a}.

\proofstep{2}{The reduced compact expression}\hypertarget{proofstep:4348657}{} 

The substitution defining \(N_0\) uses only the field characters
and requires no compact type at \(\beta\). In \eqref{calc:149d} the
additive numerator changes by \(\psi_F(2a)\), the inverse source
factor contributes \eqref{calc:163a}, and the inverse test factor,
including the scalar, contributes the inverse of \eqref{calc:161d}.
The three trace phases cancel, giving
\begin{equation}\label{calc:163d}
\fitmath{.86\linewidth}{\frac{N_{\rm compact}}{N_0}
       = \begin{cases}
             \psi_F(-a^2/q)&q\ne0,\ h=4e,\\
             1&\text{otherwise}.
         \end{cases}}
\end{equation}
\end{proof}

\begin{proposition}[The joint comparison away from scalar height \(4e\)]\label{calcs:D3.19}
Assume \(s=16e-1\), \(b'=4e\), and \(i<2e\). The signed
comparison holds for every ramified induced core except possibly
when a scalar of height \(4e\) dominates both source and test
depths. More precisely, for the joint depth \(M\ne4e\), the joint
integral satisfies \eqref{calc:164a} with exactly the two source
supplements supplied by \eqref{calc:162a}.
\end{proposition}
\begin{proof}
Use the arithmetic
test field \(H/F\) of least break \(j\) and ordinary coefficient
\(c\) of its line, with \(b\ge3j\) the odd core Swan.
Write \(v=v_F,\ t=b/2,\ D_0=s/4,\ d=c+q,\ z_E=\beta+d\),
\(M=-v z_E=\max(D_0,t,h)\), with the scalar absent or
\(h>\max(D_0,t)\) as before. We use \eqref{calc:121a} and the test offset
of \eqref{calc:128a} or \eqref{calc:155a} for \(b<4j\). We claim
\begin{equation}\label{calc:164a}
\fitmath{.86\linewidth}{K_E(\Phi,z_E)=G_E(z_E,U)\delta_D(N_{E/D}z_E)
                       \qquad(M\ne4e),}
\end{equation}
where \(\delta_D\) consists of the two supplements of \eqref{calc:162a}.
We use \(E=D\otimes_F H\) and the notation of \eqref{calc:148b}, with
\(R\otimes_F H\) for the intermediate algebra. Here
\begin{equation}\label{calc:164b}
\fitmath{.86\linewidth}{\begin{gathered}
 I=i/2\le e-1/2,\quad B=j/2\le e,\quad C=e,\quad A=e+I,\\
 r<C,\quad 2\ell=r,\quad W=A+r/2,\quad
       \Gamma=\Gamma_1=\Gamma_0=I+r-B,\quad \Gamma_2=2e-r .
 \end{gathered}}
\end{equation}
Indeed \(r\le e-1/4\) by \eqref{calc:148b}. Write
\begin{equation*}
\fitmath{.987\linewidth}{X=(M-A-e)/2,\quad Y=(M-W)/2,\quad Z=M-W-X,\quad
     R_0=I-B/2 .}
\end{equation*}
\proofstep{1}{Parity in the cubic comparison}\hypertarget{proofstep:4351671}{} 

For any \(M\ge D_0\) let \(S\) be the sum on a ground
presentation of \(N_{E/D} z_E\) in \eqref{calc:125c}, now with
precision \(A-e=I\) by \eqref{calc:162a}. As there put \(S'=0\)
when \(R_0\le0\) or \(B=I\). Otherwise put
\(S'=\Tr_{E/D}(d r_d/z_E^2)\) with \(r_d\)
from \eqref{calc:127d}. We have
\begin{equation}\label{calc:164c}
\fitmath{.86\linewidth}{v(S-S')>(A+3e)/2 .}
\end{equation}
First \(2v(S-S')\ge D_0+I\). For \(S'=0\) the traced term
of \eqref{calc:125c} gains \(B\ge I\) by geometric expansion. In the
other case use \(\Gamma_1+r\ge I\) in the squared trace
calculation following \eqref{calc:127e}. The doubled terms gain
\(e\ge I\). Since \(D_0=4e-1/4\), this only gives
\(v_D(S-S')\ge8e+i\). As at the end of \eqref{calc:162a}, \(S\) agrees
with an element of \(F+F\beta^2\) to precision strictly
above this grade. In fact it agrees with an element of \(R\)
there, since \(\beta^2\) agrees with \(-N_{D/R}\beta\)
to relative order \(e\) by the relative trace gain. For
\(S'\) replace \(z_E^2\) by \(-N_{D/R}\beta+d^2\), again
to relative order \(e\). Its two summands have distinct
orders. The resulting argument belongs to \(R\otimes_F H\)
and the error has order at least \(M/2+e>2e+I/2\).
Its trace therefore has the required precision as well.
Elements of \(R\) have even \(D\)-grade, whereas \(8e+i\)
is odd. This proves \eqref{calc:164c}, and hence equality of the cubic
phases since \(v d_1\ge-(A+e)/2\).

When \(M>4e\), use \eqref{calc:126a} and \eqref{calc:127a} with \(M\) as their
joint depth. The trace reaches the original \(L_s\) since
\(X+\ell\ge(D_0-A-e)/2\) after rounding. The joint
inequalities use \(M>4e\), and \eqref{calc:164c} replaces the only
projection step using \(D_0>4e\). Thus \eqref{calc:164a} follows
in this range.

\proofstep{2}{When the quartic has the largest depth}\hypertarget{proofstep:4353505}{} Suppose the quartic has the largest depth. 

Now \(M=D_0,\ q=0,\ \lambda=M-t\ge1/4\).
In \eqref{calc:127b} the second term gains an additional \(\lambda\)
since \(v d=-M+\lambda\), and the last is absent.
The first margin is \(e-r\ge1/4\). Hence
\begin{equation}\label{calc:164d}
\fitmath{.86\linewidth}{v x_*\ge X+1/8,\qquad Y\ge X+1/8 .}
\end{equation}
The trace estimate of \eqref{calc:148d} still holds since its proof uses
only the actual gains \(A-B,I,2A-B>0\).

When \(R_0>0\), use \eqref{calc:127d} for \(B\ne I\) and \eqref{calc:127f}
for \(B=I\). We have
\begin{equation}\label{calc:164e}
\fitmath{.86\linewidth}{v(x_*-x_a)\ge X+p/2,\qquad x_a=d_1 r_d/z_E,\qquad
 p=\begin{cases}
     R_0+1/4&B\ne I,\\
     I-r+1/4&B=I .
    \end{cases}}
\end{equation}
Indeed test \eqref{calc:127b} on \(v y>Z-p/2\). Here \(p\le e-r\):
for \(B<I\) use \(e-I\ge1/2\), for \(B>I\) use
\(e-(I+B)/2\ge1/4\), and for \(B=I\) use \(e-I\ge1/2\).
The replacement of \(dT_2(y)\) by \(T_2(r_d y)\) gains
\(\Gamma+\Gamma_1\) for \(B\ne I\) and at least \(I\)
for \(B=I\). With \(\lambda\) these gains are at least
\(\Gamma_0+p\). Apply \eqref{calc:148h} at \(x=r_d y\). The two
unwanted norms vanish since
\(2v x>-A+e-r-p+\lambda\) and
\(2v T_1(x)>A+e-2B-p+\lambda\ge0\).
The remaining term uses \eqref{calc:131f}. Duality gives \eqref{calc:164e}.

On both sets in \eqref{calc:164d} the test second coefficient is
ordinary, of order \(>(M-B)/2\). At the centre for \(B\ne I\)
use \(2X+1/4+\Gamma\) and \(r\ge B/2\).
For \(B=I\), \eqref{calc:164e} gives order at least \(2X+I+1/4\):
the pure error gains \(p+r\), the polar gains \(W-B\)
plus the orders above \(X\), and \(T_2(x_a)\) gains
\(I+\lambda\) by \eqref{calc:127g} and the product estimate in \eqref{calc:148a}.
On \(Y\) use \(2Y+\Gamma=M-e-B+r/2\).
There is no ground scalar. All other localization bounds
in \eqref{calc:126c} hold using \(X+1/8\) in place of \(X\), since
\(2(X+1/8)=4e-A-e\) and \(A\le2e-1/2\). In particular
\(2(X+1/8)>(M-A)/2,\ 4(X+1/8)>M/2\), and the source
trace reaches \(L_s\). The two extra phases on \(Y\)
are one by \(3Y+W>M,\ 4Y+B>M\). This proves \eqref{calc:126d}.

For \(R_0\le0\) both norm terms are trivial by \eqref{calc:164d} and
\(4X+B-t=-2R_0-1/4+\lambda\ge0\). For the scalar
presentation the norm argument has the further gain
\(2\lambda\). The joint cubic is killed by
\(3(X+1/8)+W>M\), using \(r\ge I\), and \eqref{calc:164c} applies.

For \(R_0>0\) the gain needed above \(4X\) for the norm
is \(2R_0+1/4-\lambda\le2R_0\). The changes in \eqref{calc:164e}
gain at least \(2p,\ p+\Gamma,\ W-B\) for the pure,
degree-two and odd changes respectively. All three exceed
\(2R_0\), using \(e>I\). The norm approximation of \eqref{calc:127d}
or \eqref{calc:127f} gains at least \(2R_0\), sufficient because
\(v x_a\ge X+\lambda/2\). This gives the norm supplement.
For the cubic the required gain above \(3X\) is
\((I-r+1/4)/2\). Now \(p\ge I-r+1/4\). The two arguments
already gain \(1/8\) by \eqref{calc:164d}--\eqref{calc:164e}, making the change
strict. The square approximation gains \(\Gamma_1\ge R_0\)
for unequal breaks and \(I-r\) for equal breaks, with
an additional \(3\lambda/2\) from the approximant.
For \(B=I\) the resulting traced cubic is one, by the gain
\(B\) in the expansion with \(r_d\in D\) and
\(M+3\lambda+2B>A+3e\). Equation \eqref{calc:164c} thus identifies
the cubic also. This finishes \eqref{calc:164a}.

\proofstep{3}{Precision of the compact character on deep units}\hypertarget{proofstep:4356927}{} 

We determine the correction \(\mu=\theta/\Lambda_0\) on
the two successive grades used in the comparison. We claim
\begin{equation}\label{calc:164f}
\fitmath{.86\linewidth}{\begin{gathered}
 \mu|_{U_D^{8e+1}}=1,\qquad
 \mu\big((1+u/\beta)(1+x)\big)=\psi_F(ax),\\
 u\in\pp_F^{-2e},\qquad x\in\pp_F^{2e}.
\end{gathered}}
\end{equation}
Indeed \(v_D\beta=1-16e\), so \(u/\beta\) represents grade
\(8e-1\) and \(x\) represents grade \(8e\). Total ramification
identifies both residue spaces with the residue field of \(F\).
Their grades are distinct and products of increments lie in
\(\pp_D^{8e+1}\). Thus these products of units represent the
whole quotient \(U_D^{8e-1}/U_D^{8e+1}\), with \(u,x\) unique
modulo \(\pp_F^{1-2e},\pp_F^{2e+1}\), respectively.

For the kernel use \eqref{calc:118c} with \(L_s=4e-i\).
The lower and upper exponent bounds on an odd unit of
grade \(v\), or a change of that grade, are at least
\(-s+v+2L_s+2i=v-8e+1\). The Fourier argument uses
only the formal phase at \(h=4e\), as in \eqref{calc:162a}.
For \(v\equiv2\bmod4,\ v\ge8e+2\), take \(y,z_1\) of
grades \(1,v-1\) on the same odd line in \eqref{calc:107q}.
The factor \(1+z_1\) and the change from \(1+y\) to
\(1+y+z_1\) both use the bound at \(v-1\). Thus the formal
value is one on representatives of every residue in grade \(v\).
Multiples of four come from the ground restriction
\(\Delta_{D/F}\), trivial on \(U_F^{2e+1}\) by \eqref{calc:161a}.
The norm and cubic supplements are trivial here by the
relation estimates at the end of Lemma~\ref{calcs:D3.17},
since \(8e+1>w>2i\). This proves the kernel assertion
by continuity.

It remains to evaluate \(1+u/\beta\) for \(v_Fu=-2e\).
In the lower quotient of \eqref{calc:118c} put \(J=6e-i\).
For \(y\in\pp_D^J\) both \(Q_\theta(y)\) and
\(\psi_F(-u e_{2,D/F}(y))\) are one, since \(J=J_s\) and
\(2J+2i>8e\). For \(x'\in\pp_D^{L_s}\) the polar term
\(u(\Tr x'\Tr y-\Tr(x'y))\) is killed since
\(-8e+L_s+J+w>0\). Translation by \(\pp_D^J\) therefore
selects the same annihilator in both sums, namely \(\pp_D^J\)
since \(2J=s+1-w\). Their ratio is one. In \eqref{calc:122h}
the norm exponent has ground order at least \(6e-i-1>0\)
and the cubic exponent has \(D\)-grade at least
\(8e-3i-2>-w\), using \(v_Dd_1\ge-4e-i\).
Finally \(\mu(1+x)=\Delta_{D/F}(1+x)=\psi_F(ax)\) by
\eqref{calc:161a}. This proves \eqref{calc:164f}.

For \(b\ge4j+1\), \eqref{calc:164a} and the formal identity of \eqref{calc:108a}--\eqref{calc:109a}
give exactly \(N_0\) in \eqref{calc:163d}. For \(3j\le b<4j\) and
\(k=\max(D_0,h)>2j\), the test argument in \eqref{calc:128a} and
the differential \eqref{calc:105k}--\eqref{calc:105l} apply. Indeed the source
increment has order \(\ge k-j>k/2\), with \(4(k-j)>8e\)
in this range, so \eqref{calc:164f} suffices. For the remaining case
\(j=2e,\ k=D_0,\ q=0\), use the test quotient on
grades \(j,b-2j+1\) of \eqref{calc:155a}, since \(M+\min(A,B)>4B\).
In \eqref{calc:154b} the increment satisfies
\begin{equation*}
\fitmath{.987\linewidth}{W_{\rm src}=\frac{\alpha\beta}{\beta^2+p\beta+n_T}
                        \equiv \alpha/\beta
                                  \pmod{\pp_D^{8e+1}},}
\end{equation*}
where \(p,n_T\) denote the arithmetic test trace and norm.
Indeed the trace term in the relative denominator gains
\(D_0-t+B\), and the norm term gains \(2(D_0-t)\ge1/2\).
Thus \eqref{calc:164f} with \((u,x)=(\alpha,0)\) gives the
required ordinary label at this particular unit. The arithmetic endpoint \eqref{calc:154a} follows from \eqref{calc:164a}
and the same formal identity. The differential proves equality
with \(N_0\) again. By \eqref{calc:163d} this proves all the claimed
signed comparisons for \(M\ne4e\).
\end{proof}

\begin{proposition}[The dominating scalar at maximal relative break]\label{calcs:D3.20}
Assume \(s=16e-1\), \(i<2e\), and \(b'=4e\). When a scalar
coefficient \(q\) of height \(h=4e\) dominates the test depth,
the joint arithmetic correction is
\begin{equation}\label{calc:165a}
\fitmath{.86\linewidth}{\frac{K_E(\Phi,z_E)}
 {G_E(z_E,U)\,\delta_D(N_{E/D}z_E)}
 =\psi_F(-a^2/q)\,\omega_{H/F}(1+a/q),}
\end{equation}
where \(H/F\) is the arithmetic test field. This correction gives
the signed comparison also at this scalar height. Together with
the preceding comparisons, it covers every signed test at
\(s=16e-1\) over every finite extension of \(\mathbf Q_2\), except
possibly for strict pairs with \(i=2e\), \(b'=4e\) and a primitive
relative Weil block.
\end{proposition}
\begin{proof}
Use the notation of \eqref{calc:164b} with \(M=h=4e>t\) and write
\(\kappa=\omega_{H/F}\). We prove \eqref{calc:165a} by showing that
its left side is unchanged when the test line is replaced by the
trivial character over the same field. This comparison takes
place over \(F\).

\proofstep{1}{Strict bound on the centre shift}\hypertarget{proofstep:4360621}{} 

We use \(X,Y,Z\) and the gains of \eqref{calc:164b}. Set
\begin{equation*}
\fitmath{.987\linewidth}{d=q+c,\quad z_E=\beta+d,\qquad
 p=\begin{cases}
     \Gamma=I+r-B&B\ne I,\\
     I-r&B=I .
    \end{cases}}
\end{equation*}
A subscript \(0\) below denotes the same calculation with
\(c=0,\ \xi=1,\ u_H=0\). This convention also applies to
the joint additive representative \(L\) of \eqref{calc:127b}.
In particular \(d_0=q,\ z_{E,0}=\beta+q\).
The formulas for \(r\) in \eqref{calc:148b} give
\begin{equation}\label{calc:165b}
\fitmath{.86\linewidth}{\begin{gathered}
 \max(B-r,I-r)\le p\le\min(e-r,A+e-2B),\\
 p+\Gamma\ge\max(I,2I-B),\qquad 2p\ge2I-B .
 \end{gathered}}
\end{equation}
Choose \(r_q,r_c\) separately by \eqref{calc:127d} in \(R\otimes_F H\)
for \(B\ne I\), by \eqref{calc:127f} in \(D\) for \(B=I\).
Write \(R_d=r_q+r_c,\ R_{d,0}=r_q\) and put
\(\varepsilon=(M-t)/2>0\). Then \(v r_q=-M/2\) and
\(v r_c=-M/2+\varepsilon\). In both cases the approximation
\(R_d^2-d\) has order at least \(-M+p\) and its change
from the zero calculation has order strictly greater, by
the separate square estimates and \(v2=e\ge p\).

We claim, writing \(u=X-M,\ L=d_1 R_d+D_1\), that
\begin{equation}\label{calc:165c}
\fitmath{.86\linewidth}{vD_1,\ vD_{1,0}\ge u+p/2,\qquad
                     v(D_1-D_{1,0})>u+p/2 .}
\end{equation}
For \(L_0\) test \eqref{calc:127b} on \(v y>Z-p/2\).
The first and third terms are killed by \(e-r\ge p\) and
\(A+e-2B\ge p\). In the second term replace \(qT_2(y)\)
by \(T_2(r_q y)\). The gain is \(\Gamma+p\) by \eqref{calc:127d}
or \eqref{calc:127g}. We use \eqref{calc:148h} with \(x=r_q y\), for which
\(2v x>-A+e-r-p\) and
\(2v T_1(x)>A+e-2B-p\). This leaves exactly the
representative \(d_1 r_q\).

For the difference \(L-L_0\) the first and third terms cancel
identically. We apply the same argument to \(c T_2(y)\) on
\(v y>Z-p/2-\varepsilon'\), with
\(0<\varepsilon'<\varepsilon\) small enough that the threshold
is at least \(Y\). This is possible since
\(2(Z-Y)=e-r/2>p\) by \eqref{calc:164b}--\eqref{calc:165b}, including \(r=0\)
where \(p=I<e\). The extra order \(2\varepsilon\) of \(c\)
gives the same inequalities for \(x=r_c y\), and permits the
same substitution. Duality gives the strict bound of \eqref{calc:165c}.

\proofstep{2}{Localization with the final norm term}\hypertarget{proofstep:4362940}{} 

Let \(x_*=L/z_E\). We have
\begin{equation}\label{calc:165d}
\fitmath{.86\linewidth}{v x_*\ge X,\qquad v T_2(x_*)\ge 2X+I=2e,\qquad
                v\big(T_2(x_*)-T_2(x_{*,0})\big)>2e .}
\end{equation}
For a product sum \(y\) from \(D,H\) of constituent orders
at least \(v_0\), the gain of \(T_2(y)\) above \(2v_0\)
is at least \(I\) by \eqref{calc:139c} and the polar gain \(W-B\ge I\).
The same gain applies on multiplying by \(r_q\) or \(r_c\)
after including its order, by \eqref{calc:127d} or \eqref{calc:127g} and
\(p+\Gamma\ge I\). We apply this to \(d_1/z_E\) by geometric
expansion. For the change use \(d_1 r_c/z_E\) and
\(-d_1 r_q c/(z_E z_{E,0})\), whose constituent orders after
the indicated multiplications are strictly above \(X\).
The remaining error \(D_1/z_E\) has order at least \(X+p/2\)
and its change has strictly greater order. Its second minor
therefore gains \(p+\Gamma\ge I\), strictly on the change.
All polars gain \(W-B\ge I\) and are strict when an argument
has changed. This proves \eqref{calc:165d}.

The proof of \eqref{calc:148d} gives \(vT_1(x_*)>(M-B)/2\).
The ground second minor, decomposed through \(H\), has
order \(>2e\) by \eqref{calc:165d} and this trace bound. On \(v y\ge Y\)
one has \(2Y+\Gamma=3e-B+r/2>2e\). In fact equality
would require \(B=e,\ r=0\), impossible since \(I<e\).
The estimates in \eqref{calc:126c} otherwise remain strict because
\(M=4e,\ A\le2e-1/2\). In particular \(2X>(M-A)/2\),
\(4X>M/2,\ 4X+2W-A>M,\ 5X+W>M,\ 6X+W-e>M,\ 8X>M\).
The source trace reaches \(L_s\), and \(3Y+W>M,\ 4Y+B>M\).
Thus the last ground norm in \eqref{calc:126c} must be retained only
at the centre. The two translations of \eqref{calc:126a} give exactly
\begin{equation}\label{calc:165e}
\fitmath{.86\linewidth}{\frac{K_E(\Phi,z_E)}{G_E(z_E,U)}
     =\psi_E(-z_E x_*^3/3)\,
        \psi_H(-dN_{E/H}x_*)\,
        \psi_F(-qN_{H/F}T_2(x_*)) .}
\end{equation}
The final factor has the same value for both inputs by \eqref{calc:165d}.
All these calculations apply also to the zero input, where
the test character and its offset are trivial.

\proofstep{3}{Changes in the norm and cubic factors}\hypertarget{proofstep:4365081}{} 

Define
\begin{equation*}
\fitmath{.987\linewidth}{J_d=N_{E/H}L-N_{D/F}(d_1)d^2,\qquad
 B_d=L^3-d_1^3 d R_d .}
\end{equation*}
The following simultaneous estimates will suffice:
\begin{equation}\label{calc:165f}
\fitmath{.86\linewidth}{\begin{aligned}
 v J_d&\ge4u+2I-B,& v(J_d-J_{d,0})&>4u+2I-B,\\
 v B_d&\ge3u+p/2,& v(B_d-B_{d,0})&>3u+p/2 .
 \end{aligned}}
\end{equation}
The cubic follows by expansion, using \eqref{calc:165c} and the
square estimate preceding it. For the norm, first replace
\(L\) by \(d_1R_d\). In degrees one and three of the
error \(D_1\) the gain above \(4u\) is at least \(W-B\),
in degree two at least \(p+\Gamma\), and in degree four
at least \(2p\). These follow by expanding at \(d_1R_d\)
using the trace, second coefficient and reciprocal trace,
as in \eqref{calc:127a}. For the difference these bounds are strict.
Indeed \(d_1R_d\) changes relatively by positive order and
the normalized error \(D_1/(d_1R_d)\) changes by strictly
more than its lower bound. The trace of the degree-one
change retains its gain, and the degree-three change does
too by Newton's identity for \(e_3\), whose multiplier is
a unit. The degree-two change uses the polar gain
\(W-B\ge\Gamma\). In this expansion, if \(v(d_1R_d)=u+\rho\)
with \(\rho>0\), a degree-\(m\) term has a further
\((4-m)\rho\) after the normalization is undone. If \(d_1=0\)
only the pure error remains. This also works for a split
algebra, since the nonzero approximant has the same order
on both factors.

For \(B\ne I\), \(N_{R H/H} R_d-d\) has order at least
\(-M+\Gamma\), and its change has higher order by the
cross trace of \(r_q,r_c\). Squaring gives the claimed
relative precision \(2\Gamma=2p\) for the quartic norm
and strict precision for the change. For \(B=I\) put
\(V_d=N_{D/R}R_d\). Then \(V_d-d\) has relative gain
\(p\) with strict gain for the change by \eqref{calc:127f} and the
cross trace of gain \(e\). Squaring gives gain \(2p\ge I\).
The difference \(N_{R/F}V_d-V_d^2=V_d(\bar V_d-V_d)\)
has relative gain \(I\), strict for its change since
\(V_d-V_{d,0}\) has order \(>-M\). This proves \eqref{calc:165f}.

After multiplying \(J_d\) by \(d/P(-d)\) the bound is
\(-B\), with strict inequality on the change, since the
multiplier changes relatively by positive order.
After dividing \(B_d\) by \(z_E^2\) the bound is at least
\(-W\), with strict inequality on the change, since
\(3u+p/2+2M+W=(p-I+r)/2\ge0\). Hence the quotient
of the two values of \eqref{calc:165e} equals the quotient computed
with \(N_D(d_1)d^2\) and \(d_1^3 d R_d\) in place of the
norm and cube of \(L\).

The substituted norm is exactly the norm supplement by
\eqref{calc:121b}. If \(R_0=I-B/2\le0\), the convention in
\eqref{calc:164c} is \(S'=0\), so the ground cubic is trivial.
Here \(B\ge2I\) and \(r=B-I/2>I\). Since
\(v(d_1R_d/z_E)\ge X\), the substituted cube is trivial as well:
\[
 v(d_1^3dR_d/z_E^2)+W\ \ge\ 3X-M+W=(r-I)/2>0 .
\]
This holds also for the zero input. For unequal breaks with
\(R_0>0\), the substituted cube gives the cubic supplement by
\eqref{calc:164c}. In using that proof with the sum \(R_d\), the two
separate square approximations give the same gain \(\Gamma_1\).
For equal breaks the cubic
after substitution is one by the trace gain \(B=I\)
from the \(H\)-terms, since \(M+2B>A+3e\), and the
ground cubic is one by \eqref{calc:164c}. Thus the left side of
\eqref{calc:165a} has precisely its value at \(c=0\).

\proofstep{4}{Evaluation at the trivial inducing line}\hypertarget{proofstep:4368241}{} 

Put \(z_0=\beta+q,\ \nu=\theta(\chi\circ N_{D/F})\)
and \(\kappa_D=\kappa\circ N_{D/F}\). The induction of the
trivial line for \(E/D\) is \(1+\kappa_D\), including
the split case. By induction of the actual roots and by
\eqref{calc:35} over \(D\), respectively, we have
\begin{equation}\label{calc:165g}
\fitmath{.86\linewidth}{\begin{aligned}
 \lambda_{E/D} K_E(\nu\circ N_{E/D},z_0)
   &=\kappa_D(z_0)\,K_D(\nu,z_0)K_D(\nu\kappa_D,z_0),\\
 \lambda_{E/D} G_E(z_0,u_D+u_q)
   &=\kappa_D(z_0)\,G_D(z_0,u_D+u_q)^2 .
 \end{aligned}}
\end{equation}
The offset in the second identity is embedded from \(D\),
so the completed-square phase is squared by trace. Both
identities use the raw additive character on \(D\).

The scalar \(\chi\kappa\) is ordinary at the same \(q\)
on orders \(>2e\), since the break of \(\kappa\) is at most \(2e\).
On the lattice of grade \(L=4e-i\) in the proof of
Lemma~\ref{calcs:D3.17}, the trace has \(D\)-grade at least
\(L+w=8e+i>8e\). Thus the same formal offset \(u_q\)
works for both scalars. Write \(G=G_D(z_0,u_D+u_q)\).
By \eqref{calc:162b}--\eqref{calc:162c} and the two supplements
computed in that lemma,
\[
 \frac{K_D(\nu,z_0)}{G}=\delta_0(q)Q_\chi(a/q),\qquad
 \frac{K_D(\nu\kappa_D,z_0)}{G}=\delta_0(q)Q_{\chi\kappa}(a/q).
\]
Since \(\kappa\) is quadratic,
\(Q_{\chi\kappa}(a/q)/Q_\chi(a/q)=\kappa(1+a/q)\).
Dividing the two identities in \eqref{calc:165g} therefore gives
\(\delta_0(q)^2Q_\chi(a/q)^2\kappa(1+a/q)\).
For \(y=a/q\) of order \(2e\), \(Q_\chi(2y)=1\)
and the polar on this grade is \(\psi_F(q y_1 y_2)\).
Hence \(Q_\chi(y)^2=\psi_F(-a^2/q)\). As
\(\delta_D(z_0^2)=\delta_0(q)^2\), this proves \eqref{calc:165a}.

\proofstep{5}{Matching both factors over the ground field}\hypertarget{proofstep:4369669}{} 

For \(b\ge4j+1\) one has \(j<2e\) since \(t<4e\).
Thus \(\kappa(1+a/q)=1\). By \eqref{calc:108a}--\eqref{calc:109a} and \eqref{calc:165a}
the arithmetic number is \(N_0\psi_F(-a^2/q)\), exactly
the compact value \eqref{calc:163d}. For \(3j\le b<4j\) and \(j<2e\)
use \eqref{calc:128a} with the additional factor of \eqref{calc:165a}, and
the same differential as after \eqref{calc:164f}.

It remains to check \(j=2e\). We use \eqref{calc:154a} and the test
quotient of \eqref{calc:155a} at \(M=4e\). The increment in \eqref{calc:154b},
writing \(z=\beta+q\) and \(p_T,n_T\) for the arithmetic
test trace and norm, satisfies
\begin{equation*}
\fitmath{.987\linewidth}{W_{\rm src}=\frac{\alpha z}{z^2+p_T z+n_T}
                     \equiv\frac{\alpha}{q}
                                      \pmod{\pp_D^{8e+1}} .}
\end{equation*}
Indeed \(v(\beta/q)=1/4\) and \(v(c/q)\ge1/2\).
Here \(\alpha\) is an ordinary coefficient of \(\kappa\)
as in \eqref{calc:149b}. Now \(v_F(\alpha/q)=2e\), so the
coordinates in \eqref{calc:164f} are \((u,x)=(0,\alpha/q)\).
By \eqref{calc:161a},
\begin{equation}\label{calc:165h}
\fitmath{.86\linewidth}{\mu(1+W_{\rm src})=\Delta_D(1+\alpha/q)
                  =\psi_F(a\alpha/q)=\kappa(1+a/q).}
\end{equation}
The arithmetic line is ordinary there, and so is the scalar
norm pullback because the trace has order \(>2e\) and the
second coefficient has order at least \(4e+I\). The compact expression \(N_0\) contains the inverse
source value. Since \(\Lambda_0^{-1}=\mu\,\theta^{-1}\),
its multiplier relative to the ordinary differential is precisely
\(\mu(1+W_{\rm src})\) of \eqref{calc:165h}. Together with
\eqref{calc:163d} this gives the two factors of \eqref{calc:165a}
with their indicated signs.

This completes the signed comparison in \eqref{calc:161b}, including
all scalar translates. Combining it with Proposition~\ref{calc:146h},
\eqref{calc:153a}, \eqref{calc:158a}, \eqref{calc:159g}, the different-four
result and \eqref{calc:160a} leaves only the primitive relative
family in the statement. For this family \eqref{calc:149a} covers induction from the
first quadratic field, and \eqref{calc:147a}, \eqref{calc:150a}, \eqref{calc:153a} and the general
outer-depth results still apply. The obstruction to using
\eqref{calc:161b} is exactly the absence of a relative arithmetic line
over the first field. The full signed theorem for all odd
\(s>16e\) is unchanged.
\end{proof}

\subsection{The relative polynomial and scalar transport}

\begin{lemma}[The primitive relative polynomial over a tame cubic]\label{calcs:D3.21}
Suppose \(s_{\rm old}=16e-1\), \(i_{\rm old}=2e\), and \(b'=4e\),
with primitive relative Weil block over \(R\). There is a totally
ramified tame cubic \(K/F\) such that, over \(RK\), this block is
induced from a quadratic of break \(l=4e_1-1\), where \(e_1=3e\).
In the new scale,
\[
 s=16e_1-3,\qquad i=2e_1,\qquad w=n=8e_1-1.
\]
The arithmetic polynomial and the original compact polynomial
satisfy \eqref{calc:166b}. Their quadratic and linear displacements
have exact excesses \(8e_1-2\) and \(8e_1-1\), respectively, and
all remaining terms have excess at least \(8e_1+1\). This is a
comparison of actual field polynomials and a reduction of the signed
comparison.
\end{lemma}
\begin{proof}
For the remaining family of Proposition~\ref{calcs:D3.20},
denote the first field by \(R/F\) and the primitive
rank-two Weil block by \(V\). Choose the tame cubic for \(V\)
as in Proposition~\ref{calcs:D1.52} over \(R\). It is totally ramified by \eqref{calc:129a},
since \(3\nmid 12e-1\). It can be written \(B=RK\) with
\(K/F\) a totally ramified tame cubic. Indeed \(R/F\) is
totally wild, so the map of tame quotients
\(G_R/P_R\longrightarrow G_F/P_F\) is an isomorphism.
Here \(P_R,P_F\) denote wild inertia. Equivalently
\(R^{\rm tame}=RF^{\rm tame}\) and \(R\cap F^{\rm tame}=F\).

We use \(e_1=3e,\ v=v_K,\ \partial=4v\) and write the new
Swan and first break as \(s=16e_1-3,\ i=2e_1\).
Then \(V|_{W_B}\) is induced from a character \(\theta\)
of a quadratic \(D/B\) of break
\begin{equation}\label{calc:166a}
\fitmath{.86\linewidth}{l=4e_1-1,\qquad S=3l,\qquad
       w=2i+l=8e_1-1,\qquad n=(s+1)/2=w .}
\end{equation}
Here \(S\) is the relative Swan over \(B\) and \(w\) the
wild different of \(D/K\). This follows from the primitive
rank-two calculation in Proposition~\ref{calcs:D1.52}, \eqref{calc:129a}. Restricting the original
quartic Weil representation to \(K\) gives induction from
\(\theta\), by the single double coset for the two fields.
We need just a quadratic inducing field over \(B\) supplied
by the cubic calculation. We do not assume that all three
quadratic fields of the projective four-group are defined over
\(B\).

Choose a true arithmetic coefficient \(\beta\) of \(\theta\)
for the raw character from \(K\), with \(\partial\beta=-s\).
Let \(\gamma\) be the original compact coefficient in the
enhanced block over \(F\), also viewed after scalar extension.
Let \(P_N(X)\) be the original ground polynomial of \(\gamma\)
and write
\begin{equation*}
\fitmath{.987\linewidth}{\begin{aligned}
 P(X)&=N_{D/K}(X-\beta)=X^4+p_3X^3+p_2X^2+p_1X+p_0,\\
 [cX^m]&=\partial c+(4-m)s.
\end{aligned}}
\end{equation*}
Let \(d_1\) represent the character in \eqref{calc:131f} at one,
namely \(\psi_D(d_1y)=\psi_K(e_{2,D/K}(y))\) on
\(\partial y\ge-4e_1+1\). The polar vanishes there since
\(w=8e_1-1\). Put \(C=N_{D/K}d_1\). Then
\begin{equation}\label{calc:166b}
\fitmath{.86\linewidth}{P_N(X)=P(X)+C X^2-p_1 X+\mathcal R(X),}
\end{equation}
where every term of \(\mathcal R(X)\) has excess at least \(8e_1+1\).
The quadratic and linear corrections have exact excesses
\(8e_1-2\) and \(8e_1-1\), respectively. This compares
coefficients of actual field polynomials without a compact
base change.

\proofstep{1}{The two relative coefficients}\hypertarget{proofstep:4375674}{} 

Write \(X^2-pX+u\) for the relative polynomial of
\(\beta\) over \(B\) and \(X^2-p_N X+u_N\) for the
relative polynomial of \(\gamma\) from \(R\).
We use the intrinsic order \(v_B=2v\). We have
\begin{equation}\label{calc:166c}
\fitmath{.86\linewidth}{\begin{gathered}
 v_Bp=-6e_1+1,\qquad v_Bp_N\ge-6e_1+3,\qquad
 v_Bu=v_Bu_N=-s,\qquad v_B(u_N/u-1)\ge3e_1 .
 \end{gathered}}
\end{equation}
For the first equality the arithmetic trace has exact grade
\(-s+l\) in \(D\) since \(l<4e_1\). For the second use
the original trace bound \(v_R p_N\ge-6e+1\).
For the last estimate normalize both coefficients by
\(\varpi=\pi_R^{2e}\), of \(B\)-grade \(i\), to use the
conductor-one character \(\psi_B(\varpi^{-1}\cdot)\).
The tame rank-two estimate \eqref{calc:104b} for \(V\) gives relative
order \(>3l/4=3e_1-3/4\). This is the untranslated
norm estimate in the proof of \eqref{calc:151c}, before weakening
the bound to include dominant scalar shifts.
In the same normalization the determinant comparison gives
\begin{equation}\label{calc:166d}
\fitmath{.86\linewidth}{v_B(p_N-p-\delta)\ge-3l/4-i,\qquad
       \delta=\varpi^{-1}\alpha_B,\quad v_B\alpha_B=-l,}
\end{equation}
with \(\alpha_B\) an ordinary coefficient of \(\omega_{D/B}\)
as in \eqref{calc:104b}. In particular \(p\) agrees with \(-\delta\)
to positive relative order.

\proofstep{2}{Identifying the leading norm}\hypertarget{proofstep:4377045}{} 

The gain \(4e_1\) of \(e_{2,D/K}\) in \(\partial\)-grades
follows from \eqref{calc:139c} or the coefficient argument of \eqref{calc:160a}.
It implies \(\partial d_1\ge-6e_1+1\) by duality.
On \(\partial y\ge-2e_1\) we have
\(\psi_K(e_{2,D/K}(y))=\psi_B(N_{D/B}y)\)
since \(v_B\Tr_{D/B}y\ge \lceil(-2e_1+l)/2\rceil>0\). For the character on the
right use the norm representative of \eqref{calc:130b} over \(B\) with
coefficient \(\varpi\) in the normalized character.
The representation of the additive norm phase there holds
at negative height as well. Indeed the digit construction
gives \(N r_{\varpi}/\varpi\) of relative error at least
\(l/2\) in \(B\), and
\(\partial y\ge-2e_1>-i-l/2\) is inside the stated
test domain. No linearization of a scalar character of
negative height is used. Returning to raw units gives
\begin{equation*}
\fitmath{.987\linewidth}{d^*=\varpi^{-1}d_{D/B}r_{\varpi},\qquad
 \partial d^*=-6e_1+1,\qquad
         N_{D/B}d^*\in-\delta\, U_B^1}
\end{equation*}
by \eqref{calc:130c}. Duality at grade \(-2e_1\) gives
\(\partial(d_1-d^*)\ge-6e_1+2\). Hence
\begin{equation}\label{calc:166e}
\fitmath{.86\linewidth}{v_K C=-6e_1+1,\qquad
                  C/(N_{B/K}p)\in U_K^1 .}
\end{equation}
\proofstep{3}{Taking the absolute polynomials}\hypertarget{proofstep:4378321}{} 

Expand \(P\) as the product of the relative polynomial and
its conjugate over \(K\). The cubic coefficients on both
sides have order at least \(-2e_1+1\), hence excess at
least \(8e_1+1\). For degree two the contribution
\(\Tr_{B/K}(u_N-u)\) has excess at least
\(2(3e_1+i)=10e_1\) by \eqref{calc:166c}. The norm of \(p_N\) has
excess at least \(8e_1+6\). The negative of the norm of
\(p\) agrees with \(C\) modulo positive relative order by
\eqref{calc:166e} and residue characteristic two, giving \eqref{calc:166b}
in degree two. The change of the constant term has excess
at least \(2\min(3e_1+i,6e_1)=10e_1\) by expanding
\(N_{B/K}(u_N/u)\).

Finally \(p_1=-\Tr_{B/K}(p\bar u)\).
The input has order \(-22e_1+4\) in \(B\), which upon
adding the break \(i\) is even. The trace therefore has
exact order \(-10e_1+2\) by the consecutive trace ideals.
The corresponding compact coefficient has order at least
\(-10e_1+3\). This proves the asserted linear excess and
completes \eqref{calc:166b}.

This is a reduction. In particular the leading displacement
comes from the norm of the representative in the scalar
calculation. The ordinary grade of the original compact
quartic is \(8e_1\) after scaling, so neither of the two
displayed changes can simply be dropped.
\end{proof}

\begin{lemma}[Ground presentations at the norm boundary]\label{calcs:D3.22}
In the tame cubic setting of \eqref{calc:166a}, every actual ground
quadratic test polynomial \(Q\) admits a signed product \(f\) of
ground linear endpoints and a ground multiple satisfying
\eqref{calc:167a}. At the arithmetic coefficient, the quotient
\(f(\beta)/Q(\beta)-1\) has grade at least \(8e_1+1\), the values
of \(\theta\) agree, and the logarithmic-derivative phases agree
as in \eqref{calc:167b}. These statements also hold after common
endpoint normalization. They give the algebraic reduction for
\eqref{calc:166a}. The signed comparison in
Corollary~\ref{calcs:D3.31} also requires the subsequent joint
calculation.
\end{lemma}
\begin{proof}
Keep the orders \(\partial=4v_K,\ s=16e_1-3\) of \eqref{calc:166a}
and weight \(X\) by \(-s\). Let
\(Q(X)=N_{H_N/F}(X+d)\) be the quadratic polynomial of the
ground compact test, with any of the scalar moves
of \eqref{calc:161d}. In particular the depth of \(d\) differs from
\(s_{\rm old}/4\). There is a signed product \(f\) of
ground linear endpoints and a ground multiple with
\begin{equation}\label{calc:167a}
\fitmath{.86\linewidth}{f(\gamma)=Q(\gamma),\qquad
          f/Q-1=P_N(X)J(X)/X^4,\qquad
                    \operatorname{wt}J\ge3 .}
\end{equation}
Indeed divide \(Q\) by its dominant monomial, either \(X^2\)
or the constant norm. Represent the resulting principal unit
at \(\gamma\) by principal units from the two ground lines
and a principal ground unit, using \eqref{calc:107q} and then \eqref{calc:107p}
for the exact deep remainder. Restore the same monomial
to form \(f\). Every principal increment has positive ground
quartic weight, hence scaled weight at least three.
This includes the increments of the normalized polynomial.
In the numerator of \(f/Q-1\), after clearing denominators,
\(P_N\) divides exactly by evaluation at \(\gamma\).
It has the weight of \(X^4\), and all denominators have
unique dominant monomials. This proves \eqref{calc:167a}.

At the arithmetic coefficient the following three comparisons
are exact:
\begin{equation}\label{calc:167b}
\fitmath{.86\linewidth}{\begin{aligned}
 \partial\big(f(\beta)/Q(\beta)-1\big)&\ge 8e_1+1,\\
 \theta(f(\beta))&=\theta(Q(\beta)),\\
 \psi_D\left(\frac{\beta H(\beta)}{P'(\beta)}
                          \frac{f'(\beta)}{f(\beta)}\right)
 &=\psi_D\left(\frac{\beta H(\beta)}{P'(\beta)}
                          \frac{Q'(\beta)}{Q(\beta)}\right)
                  \quad \big(\operatorname{wt}H\ge-4s+8e_1-2\big).
 \end{aligned}}
\end{equation}
Take \(H\) polynomial. The first line follows from \eqref{calc:166b}
and \eqref{calc:167a}. The second uses \(s-w=8e_1-2\).
For the third, \(X P_N'/X^4\) has weight at least \(8e_1\)
by the compact different after scaling. Indeed the derivative
at the ground coefficient has that relative grade, and the
nonzero terms in \(X P_N'\) have distinct valuation classes
modulo four. Logarithmic differentiation of \eqref{calc:167a} thus gives
\begin{equation*}
\fitmath{.987\linewidth}{\partial\left(\beta\left(\frac{f'}f-\frac{Q'}Q\right)(\beta)
                               \right)\ge 8e_1+1 .}
\end{equation*}
Here \(X\,d/dX\) preserves a weighted lower bound for \(J\).
Since \(\partial P'(\beta)=-3s+w\), the difference in the
raw exponents has grade at least
\(-s+8e_1-2-w+8e_1+1=2-w>-w\).
This proves \eqref{calc:167b}. These comparisons also hold after
normalizing both \(f,Q\) by the same product of endpoints.

In particular use \(H=C X^2\), \(H=P_N-P\), or their
difference. The norm phase of \eqref{calc:122h} on the chosen list
can be replaced by its logarithmic derivative on \(Q\)
as in \eqref{calc:118b}, even though the unrestricted exact-relation
bound is only \(s-4(6e_1-1)+w=0\). The same substitution
applies to the linearized change of polynomial. For clarity,
if \(H=h_3X^3+h_2X^2+h_1X+h_0\), partial fractions give
\begin{equation}\label{calc:167c}
\fitmath{.86\linewidth}{\Tr_{D/K}
       \frac{\beta H(\beta)}{P'(\beta)(\beta+t)}
                       = h_3+\frac{tH(-t)}{P(-t)} .}
\end{equation}
This explains why one should keep the full polynomial change
through the calculation rather than truncate an additive phase
using only the two leading excesses in \eqref{calc:166b}.

\proofstep{1}{Three parts of the tame cubic comparison}\hypertarget{proofstep:4384040}{} 

These three parts of the reduction are proved in \eqref{calc:168a}--\eqref{calc:170a}.

1. The normalized scalar endpoints are compared over the
   tame cubic on the ground list \eqref{calc:167a}, using the tame
   induction argument of \eqref{calc:154i}. The scalar references
   are retained. This comparison relates the induced arithmetic
   line to the cube of the original compact roots.
   For shifts from \(F\), the scaled heights are multiples of three.
   The stationary parameters in \eqref{calc:131e} are
   \(K_0=4e_1-1,\ G=4e_1,\ L_s=2e_1,\)
   \(J_s=4e_1,\ L'_s=4e_1-1\). The next height
   below the quartic is at most \(4e_1-3\). Thus the fourth
   norm term requires comparison of \(4L'_s\) with four times
   the scalar height; comparison with \(s\) does not suffice.
2. The identities \eqref{calc:167b}--\eqref{calc:167c} relate the polynomial
   change to the norm supplement. The formal Gaussian and
   cubic supplement are compared on the same list. The joint
   centre has parameters
   \(A=2e_1-1/4,\ I=e_1,\ C_{\rm rel}=e_1-1/4\)
   in \eqref{calc:148b}. When the quartic dominates, the scaled gap to
   an odd test core is at least \(3/4\).
3. The compact test over \(F\) is compared through its
   cubed scalar endpoints at ground arguments, with the two
   test fields treated separately as in \eqref{calc:154a}. This
   comparison includes the reference factors and odd-power
   descent needed for signed equality over \(F\).
\end{proof}

\begin{lemma}[Normalized scalar transport for the primitive block]\label{calcs:D3.23}
In the setting of \eqref{calc:166a}--\eqref{calc:167a}, put
\(H=P_N-P=\sum_{m=0}^3h_mX^m\) and
\(X_t=H(-t)/P(-t)\). For every ground scalar \(t\in F^\times\),
the normalized scalar label ratio is the formal scalar correction
times the supplement \(\delta(t)\) and the phase
\[
 \psi_K\!\left(tX_t+\mathbf1_{h>D_0}h_3\right),
 \qquad h=-v_Kt,\quad D_0=(16e_1-3)/4,
\]
as stated exactly in \eqref{calc:168b}. On ground elements the
ratio is \(\Delta_{D/K}\). The identity compares the arithmetic
label with the cube of the original compact label.
\end{lemma}
\begin{proof}
Continue \eqref{calc:166a}--\eqref{calc:167a}. We check the reduction and prove the scalar
identity needed on the ground list. Write \(a=e_1=3e\) in
\eqref{calc:168a}--\eqref{calc:170e}, \(D_0=s/4=4a-3/4\), \(v=v_K\) and
\(\partial=4v\). All unqualified traces and additive characters
use the raw normalization. Set
\begin{equation*}
\fitmath{.987\linewidth}{H=P_N-P=\sum_{m=0}^3 h_m X^m,\qquad
 X_t=H(-t)/P(-t),\qquad C=N_{D/K}d_1.}
\end{equation*}
In particular the four excess bounds of \eqref{calc:166a}, divided by four
in ascending degree, are
\begin{equation}\label{calc:168a}
\fitmath{.86\linewidth}{5a/2,\qquad 2a-1/4,\qquad 2a-1/2,\qquad 2a+1/4 .}
\end{equation}
For a check, the relative norm error of order \(3a\) in \(B\)
gives order \(\min((3a+2a)/2,3a)\) in the constant.
The relative trace at \(p\bar u\) is exact because the input
order plus the break is even. In degree two one needs just the
first residue of \(C/N_{B/K}p\), for which the annihilator of
grade \(-2a\) is exactly grade \(-6a+2\) as used in \eqref{calc:166e}.
The presentation proof \eqref{calc:167a} uses only that the test polynomial
is over \(F\) and the depths differ. Thus it applies also to
the true arithmetic quadratic test coefficient over \(F\).
Indeed the two derivative bounds there use respectively
\(8a+3\) and \((8a-2)+3\) after differentiation of the two
factors \(P_N/X^4,J\). The latter gives the weaker bound
\(8a+1\), which suffices.

Let \(r\) be the formal value \eqref{calc:107c} over \(K\), with the
quadratic refinement obtained by removing the cubic in \eqref{calc:122c}.
Let \(\delta(t)\) be the product \eqref{calc:122h}, \(\delta(0)=1\).
On ground scalars \(t\in F^\times\) put \(h=-v t\) and
\(L_t=X\) below \(D_0\), \(L_t=t\) above it. We use
\(r(L_t)=r(\beta)\) below and \(\Delta_{D/K}(t)\) above.
For the original compact label \(\Lambda\) at \(\gamma\),
\begin{equation}\label{calc:168b}
\fitmath{.86\linewidth}{{\frac{\theta((\beta+t)/L_t(\beta))}
                {\Lambda((\gamma+t)/L_t(\gamma))^3}
  =\frac{r(\beta+t)}{r(L_t)}\delta(t)\,
   \psi_K\!\left(tX_t+{\bf1}_{h>D_0}h_3\right).}}
\end{equation}
On \(g\in F^\times\) the ratio of the two labels is
\(\Delta_{D/K}(g)\) by the determinant and tame restriction.

\proofstep{1}{The scalar support}\hypertarget{proofstep:4388564}{} 

We use \(K_0=4a-1,\ G=4a,\ H_0=6a-1,\ \alpha=2a\)
in Proposition~\ref{calc:131}. Here \(w=2G-1\). The first bound of \eqref{calc:131c}
follows also by the quadratic decomposition of \eqref{calc:166a}.
The second bound of \eqref{calc:131c} and the last of \eqref{calc:131d} hold with
\(2G-1\) in place of \(2G\). In their basis proof the pure
terms still gain \(2G\) since \(\partial2=G\), and the polar
gains \(w\). The norm of \(r_t\) retains gain \(2G\) by
\eqref{calc:122g}, since \(2w\ge2G\). The ordinary and residual grades $(I,L,J,L')$ in
\eqref{calc:131e}, \eqref{calc:122a} satisfy
\[
 (I,L,J,L')=(6a-1,\,2a,\,4a,\,4a-1)\qquad(N=s).
\]
At $N=16a$ they satisfy
\[
 (I,L,J,L')=(6a+1,\,2a+1,\,4a+1,\,4a+1).
\]
At \(N=4h\ge16a\) add \(2(h-4a)\) to each component of the grade vector at $16a$.
At \(N=s\), \(2L=J\) and the margins of
\(4L+w,2L+L'+w,3L+w+G,2L+2L'+G\) over \(N\) are
\(2,1,2a+2,1\). The scalar ordinary estimates use
\(L+w,2L+G,4L>2h\) and \(2I+G,4I>N\).
For the final norm difference compare \(4L'=16a-4\)
to \(4h\le16a-12\), since ground heights are multiples of
three. The grade vector at $N=16a$ has all the same strict inequalities,
including \(4L'>4h\), and they persist. Thus the full
localization \eqref{calc:122c}--\eqref{calc:122f} holds, with no residual scalar
character at the first upper height.

On \(J_{4h}=2h-4a+1\) the error in
\(E(r_t y)-t E(y)\) has grade at least one by the weakened
bound above. Duality gives
\(\partial(d(t)-r_t d_1)\ge-2h-4a+1\).
The four norm gains of \eqref{calc:131f} are at least \(4\alpha\).
The two final margins in \eqref{calc:122h} are
\(N-3h-4a+1\) and \(2N-6h-8a+2\), both positive
even at \(h=4a\). This proves the asserted two supplements.

\proofstep{2}{Tame induction with both references retained}\hypertarget{proofstep:4390283}{} 

We use the actual standard roots divided by the untwisted quartic
root below, and by the fourth power of the scalar root above.
The arithmetic ratios after restriction to \(K\) are the cubes
of the original ratios by the virtual dimension zero argument
of \eqref{calc:154i}. The scalar linearizer survives tame norm pullback.
Insert the matched original compact formulas cubed. In the lower
ratio the two additive changes \(\psi_K(4t)\) cancel, and the
relative norm argument gives \(\chi_K(1+X_t)\). In the upper
ratio the change of trace is
\(\Tr\beta-\Tr\gamma=h_3\)
with the second trace taken in the original polynomial.
The same norm quotient occurs, with the scalar Gaussian
denominator of \eqref{calc:107c}. For degree \(m\) the lower bound in
\eqref{calc:168a} gains \(m(D_0-h)\) below and
\((4-m)(h-D_0)\) above. Hence \(vX_t>h/2\) at positive
ground heights, and the norm quotient gives
\(\psi_K(tX_t)\). For nonpositive heights the unit arguments
are killed by the ordinary laws, and the formal scalar change
and both supplements are trivial as in \eqref{calc:122d}.
This proves \eqref{calc:168b}. Its additive phase is precisely \eqref{calc:167c}
applied to the logarithmic derivative of \((X+t)/L_t\).
The calculation requires no compact base change and no
identification of an absolute untwisted root after restriction.
\end{proof}

\section{Joint comparison over a tame cubic extension}\label{sec:group-D3.24}\runningguide{Part \thepart\quad\S\thesection\qquad Joint comparison over a tame cubic extension}

We evaluate the joint integral after a tame cubic extension.
To descend the factor with its sign we also need the values at the
closed midpoint, including the cases of maximal first or relative
break.

\subsection{Descent of the joint integral}

\begin{lemma}[The joint integral over the tame cubic]\label{calcs:D3.24}
Retain the primitive relative setting of \eqref{calc:168a}, and
let the test arise from ramified induction over \(F\), with
scaled break \(j\), odd core Swan \(b\ge3j\), and
\(3\mid j,b\). For every ground endpoint presentation \(f\)
of the quadratic test polynomial \(Q\) as in \eqref{calc:167a},
\begin{equation}\label{calc:169a}
\fitmath{.86\linewidth}{r(f(\beta))=r(Q(\beta)),\qquad
 K_E(\Phi,z_E)=G_E(z_E,U)\,\delta[f].}
\end{equation}
The identity includes the first upper scalar height and uses a
test offset at its true ordinary grade.
\end{lemma}
\begin{proof}
Use \(H\) for the arithmetic test field after extension to \(K\)
and \(\mathcal H=P_N-P\) for the polynomial difference.
Put \(t=b/2\) in the scaled valuation.
Take the ground arithmetic coefficient \(c\) of its line \(\xi\)
in the original quadratic field. It remains ordinary for the
norm pullback over \(K\) by the tame trace. Make the scalar moves
of \eqref{calc:149a}, so \(q=0\) or \(-v q=h>\max(D_0,t)\). Put
\begin{equation*}
\fitmath{.987\linewidth}{d=c+q,\quad E=D\otimes_K H,\quad z_E=\beta+d,\quad
 Q(X)=N_{H/K}(X+d),\quad M=-v z_E,\quad \lambda=M+v d .}
\end{equation*}
For a signed ground list \(f\) as in \eqref{calc:167a} at \(Q\), write
\(\delta[f]=\prod_i\delta(t_i)^{m_i}\), ignoring constant
multipliers. In \eqref{calc:169a}, \(\Phi\) is the product of the
three arithmetic norm
pullbacks and \(U\) is the sum of the offsets of \eqref{calc:121a}.
Take \(u_H\) from the actual test on the closed midpoint
\(v_H y\ge\lceil(b-j)/2\rceil\). Indeed, on this ideal
\(\psi_H(cy)/\xi(1+y)\) has polar \(\psi_H(cyy')\)
by the ordinary law, since \(b-j>0\). Trace duality
after division by the half-square gives \(u_H\). The
joint calculation uses only the open midpoint, where
any offset trivializing the refinement suffices. This
choice also gives the actual test reference at the closed
midpoint in \eqref{calc:170b}.

\proofstep{1}{Formal relations and the arithmetic presentation}\hypertarget{proofstep:4393774}{} 

For the formal part alone use common square scaling as at
\eqref{calc:120f}. Multiply all coefficients and probes by \(\rho^{-2}\),
all offsets by \(\rho^{-1}\), for \(v\rho\) sufficiently large.
The change of variable by \(\rho\) preserves the formal
Gaussians and transports the midpoint conditions \eqref{calc:32}.
Constants correcting a presentation change only by squares.
Thus \eqref{calc:107e}--\eqref{calc:107o} give the character \(r\), and
\eqref{calc:108f}--\eqref{calc:109i} may be used on an exact \(K\)-presentation
of \(Q(\beta)\) supplied by \eqref{calc:107p}--\eqref{calc:107q}.
To return to the particular ground list use \eqref{calc:118c} on grades
\(L_s=2a,\ I_s=6a-1\). The formal upper translation is
valid since \(2a+4h-s\ge L_{4h}=2h-6a+1\) for \(h\ge4a\).
The two exponents on an odd increment of grade \(n\), or
a change of that grade, have lower bound
\(-s+n+2L_s+4a=n-8a+3\).
The ground character kills \(U_K^{2a}\), since it is the
restriction of the quadratic character of break \(4a-1\)
over the first quadratic field. By \eqref{calc:107p}--\eqref{calc:107q} this gives
\(r(U_D^{8a})=1\), proving the first assertion by \eqref{calc:167b}.
No extension of the norm supplement alone to a character is used.

\proofstep{2}{A uniform estimate for the centre}\hypertarget{proofstep:4395082}{} 

In \eqref{calc:148b} write \(B=j/2\) for the test gain, using \(R_1\)
for the first quadratic field of \eqref{calc:166a}. Set
\begin{equation}\label{calc:169b}
\fitmath{.86\linewidth}{\begin{gathered}
 I=a,\quad f_0=C_{\rm rel}=a-1/4,\quad A=a+f_0,\quad
 3/2\le B\le a,\qquad
 r_1=B/2\ (B<a),\quad 0\le r_1\le B/2\ (B=a),\\
 2\ell=r_1,\quad W=A+\ell,\quad
 \Gamma=\Gamma_0=a+r_1-B,\quad
 X=(M-A-f_0)/2,\quad Y=(M-W)/2,\quad Z=M-W-X .
 \end{gathered}}
\end{equation}
Here \(r_1\) is the trace gain of \(R_1H/R_1\). Indeed
\(r_1<f_0\) and the other second-minor gain
\(2f_0-r_1\) is at least \(\Gamma\).
Write \(\epsilon=(4a-M)_+\). It vanishes unless
\(M=D_0\), in which case \(\epsilon=3/4\) and
\(\lambda\ge3/4\). This uses the spacing of the scaled
ground depths, including the odd test depth.

Let \(L\) represent the restriction \(\psi_E(-Ly)\) in
\eqref{calc:127b} on \(v y>Y\), and \(x_*=L/z_E\). Put
\begin{equation*}
\fitmath{.987\linewidth}{p'=f_0-r_1,\quad p=\min(p',A+f_0-2B),\quad X'=X+\epsilon/2 .}
\end{equation*}
We have \(p\ge a-r_1-1/2\ge\epsilon\).
The three margins of \eqref{calc:127b} at \(Z\) are at least
\(p',\lambda,A+f_0-2B\). Therefore
\(v x_*,Y\ge X'\). Let \(r_d\) be given by \eqref{calc:127d} if
\(B<a\), and by the trace-one projection and quadratic
digits of \eqref{calc:127f} if \(B=a\). We claim
\begin{equation}\label{calc:169c}
\fitmath{.86\linewidth}{\begin{aligned}
 v(L-r_d(d_1-d_H(1))-d_H(q))&\ge X-M+p'/2,\\
 v(x_*-d_1r_d/z_E)&\ge X+p/2 .
 \end{aligned}}
\end{equation}
The representatives \(d_H(u)\) are those of \eqref{calc:157f}, including
\(d_H(0)=0\). Test \eqref{calc:127b} on \(v y>Z-p'/2=(M-A)/2\).
The first term is trivial. In replacing \(d T_2(y)\) by
\(T_2(r_d y)\), the gain over \(2v y+v d\) is at least
\(\Gamma+p'=A-B\). Indeed use \(2\Gamma\) for \(B<a\),
and \(\min(r_1+\min(f_0,a-r_1),2f_0-r_1)\) at equality.
Apply \eqref{calc:148h} to \(x=r_d y\), of order \(>-A/2\).
The relative norm term is killed, and the trace to \(D\)
reaches the domain of \(d_1\). Retain the two test norm
terms as in \eqref{calc:157f}, since \(v T_1(x)>-B/2\) and
\(v T_1(y)>(M-B)/2\). This proves the first line by
duality. After division by \(z_E\) each retained term has
order at least \(X+(A+f_0-2B)/2\), proving the second.

\proofstep{3}{Localization using the test minors}\hypertarget{proofstep:4397404}{} 

On sums of products from \(D,H\) of constituent orders
at least \(v_0\), the first and second test minors have
orders at least \(v_0+A,2v_0+a\) by \eqref{calc:131c} and the trace
polar. We use the geometric expansion of \(1/z_E\).
Testing \eqref{calc:127b} at \(y=u/z_E\), \(u\in H\),
\(v u\ge-(M+B)/2\), gives \(vT_1(x_*)>(M-B)/2\)
as in \eqref{calc:148d}. On both the centre and \(v y\ge Y\) we have
\begin{equation}\label{calc:169d}
\fitmath{.86\linewidth}{vT_2\ge 2X+a-1/4=M-2a+1/4 .}
\end{equation}
Indeed use the first line of \eqref{calc:169c}. Before its error,
multiplication by \(r_d\) retains the product estimate for
\(B=a\) since \(r_d\in D\), and for \(B<a\) by \eqref{calc:127d}
since \(2\Gamma\ge a\). All constituent orders after division
are at least \(X\). The pure error gains
\(p'+\Gamma=A-B\), and the polar gains \(W-B\), both at
least \(a-1/4\). On the second set use \(2Y+\Gamma\).
This proves ordinary precision \(>(t-B)/2\), and even
\(>M/2\) when the scalar is present. Retaining the two
representatives avoids equality at \(B=a,r_1=0,M=4a\).

The source trace reaches \(L_s\) by \(X'\ge a/2+1/4\).
For the expansion of \eqref{calc:126c} use \(2X'>(M-A)/2\),
\(3X'+W-B>(M-B)/2,\ 4X'>M/2\).
The ground second minor is ordinary when needed by \eqref{calc:169d}
and the trace bound. The error bounds
\(4X'+2W-A,4X'+2W-B,5X'+W,6X'+W-f_0,8X'\)
all exceed \(M\), by substitution of \eqref{calc:169b}.
For the sixth coefficient use
\(\Gamma\ge W-B-f_0,\ 2(W-B)\ge W-f_0\).
On the second set \(3Y+W>M\) and
\(4Y+B-M\ge B-r_1-1/4>0\). Thus the multiplicative and
additive translations of \eqref{calc:148a} give exactly \eqref{calc:126d}, namely
\begin{equation}\label{calc:169e}
\fitmath{.86\linewidth}{\frac{K_E(\Phi,z_E)}{G_E(z_E,U)}
       =\psi_E(-z_E x_*^3/3)\,\psi_H(-d N_{E/H}x_*) .}
\end{equation}
\proofstep{4}{Norm and cubic supplementary values}\hypertarget{proofstep:4399263}{} 

For the fourth norm the gain required over \(4X\) is
\(M-\lambda-B-4X\le2a-B-1\).
The three bounds \(W-B,\ p+\Gamma,\ 2p\) are strictly
larger. For \(B<a\) use \(p=f_0-r_1\), since in this
case \(B\le a-3/2\). For \(B=a\) use
\(p=\min(f_0-r_1,a-1/2)\). Thus \eqref{calc:169c} allows replacement
of \(L\) by \(d_1r_d\) in the norm, exactly as after \eqref{calc:148h}.
The norm approximation to \(d^2\) gains \(2a-B\) for
\(B<a\), and at least \(\min(f_0,a,2(a-r_1))\) at equality
by the proof of \eqref{calc:127f}. The result is
\(\psi_H(-C d^3/P(-d))\). By \eqref{calc:167b}--\eqref{calc:167c} with
\(C X^2\) this is the norm part of \(\delta[f]\).

For the cubic the necessary gain over \(3X\) is
\((A+3f_0-r_1-M)/2\le(a-1-r_1+\epsilon)/2\).
Both arguments have order at least \(X'\), so their cubic
difference gains \(p/2+\epsilon\), strictly sufficient.
The square approximation gains at least \(f_0-r_1\).
This gives the exponent \(-d_1^3 d r_d/(3z_E^2)\).
For the list sum \(S\) of \eqref{calc:122i}, projection \eqref{calc:125c} holds
to order \(a\). Indeed \eqref{calc:167b}'s logarithmic derivative
bound exceeds \(4a\) in quartic grades, so the same
projection works for this approximate arithmetic relation.
When \(B<a\), put \(S'=\Tr_{E/D}(d r_d/z_E^2)\).
In squaring, the square error gains \(\Gamma+r_1=a\)
after tracing from \(R_1H\) to \(R_1\) by geometric
expansion as after \eqref{calc:127e}. Doubled products gain \(a\).
For \(B=a\) put \(S'=0\). The right side of \eqref{calc:125c}
gains \(B=a\) by geometric expansion, and the substituted
cube is killed by the same trace gain since \(r_d\in D\)
and \(M+2B>A+3f_0\). Consequently in both cases
\(2v(S-S')\ge D_0+a=5a-3/4>A+3f_0=5a-1 .\)
As \(v d_1=-(A+f_0)/2\), this proves the cubic equality.
It completes \eqref{calc:169a}, including the first upper scalar height.
\end{proof}

\begin{proposition}[Signed descent at the first boundary conductor]\label{calcs:D3.25}
Let \(F/\mathbf Q_2\) be finite, and let \(s\ge16e-1\) be an odd
minimum Swan conductor. The correspondence of
Proposition~\ref{calc:146h} is a bijection on supercuspidal classes
preserving the determinant and all signed rank-one and rank-two
tests on every scalar-twist orbit. This includes the primitive
relative family left open in Proposition~\ref{calcs:D3.20}.
\end{proposition}
\begin{proof}
For this remaining family, let \(Y\) denote the original quartic,
\(T\) the ramified induced core and \(k=\max(D_0,h)\), omitting
the scalar when absent. Take a least-break induction, so
\(b\ge3j\). The scalar moves of \eqref{calc:149a} preserve the enhanced
source and primitivity of its relative block, since tensoring
by a character commutes with induction in both directions.
Write \(p=\Tr c,\ n=Nc\) and \(\kappa\) for
the quadratic character of the arithmetic test.
When $k>t$, use the reference factor $w(Y\chi)^2$ on both sides;
when $k<t$, use $w(T)^4$. On the compact side take the corresponding
compact roots. The auxiliary quantities are
\begin{equation}\label{calc:170a}
 (\mathcal U(X),V_P)=
 \begin{cases}
 (Q(X)/(X+q)^2,\,P(-d)),&k>t,\\
 (Q(X)/n,\,P(-c)/c^4),&k<t.
 \end{cases}
\end{equation}
Above, \(q=0\). Define \(G_P=P(-q)\) below and \(G_P=1\)
above, \(V_P=G_P\ell_P(1+x_P/c)\) in the basis \(1,c^{-1}\).
We use the same definitions for \(P_N\). In particular \(x_{P_N}\)
is ground, whereas \(x_P\) need only belong to \(K\).

\proofstep{1}{Compact test removal before scalar extension}\hypertarget{proofstep:4402714}{} 

First work over \(F\), dividing the scaled valuations and depths
by three, and denote the original depths by
\(j_{\rm old}=j/3,\ k_{\rm old}=k/3\).
For \(3j\le b<4j\) we have \(k>t\).
Use the test differential in step~\hyperlink{proofstep:4244603}{(1)}
of Lemma~\ref{calcs:D3.8}
on the original compact expression. Indeed the original
quartic has minimum increment \(2e\) and wild different
\(8e\), so its trace gain is \(2e\ge j_{\rm old}/2\).
Since \(2j_{\rm old}-k_{\rm old}\le1/4<e\), the enhanced
law following \eqref{calc:154f} gives \eqref{calc:154b}.
Thus the compact number takes the form \eqref{calc:154a}
with the original compact quartic and the arithmetic test
\(c,\xi\), with \(R_x=1\) as verified below. This uses only
the test calculation. It requires neither an arithmetic
quartic line over \(F\) nor a prior identification of the
arithmetic root with \eqref{calc:154a}.
For \(b\ge4j+1\) use the common
coefficient of the rank-two result before \eqref{calc:18}.

In both cases the inverse coefficient satisfies
\begin{equation}\label{calc:170b}
\fitmath{.86\linewidth}{v(x_{P_N}/c),\ v(x_P/c)\ \ge\ |k-t|+j/2>j/2 .}
\end{equation}
Indeed after scaling \(c\) to a unit, the first and third
terms of \eqref{calc:149c} gain at least \(j/2\) by the trace ideal.
Even powers, in either orientation, have inverse coefficient
divisible by the scaled trace, of order at least \(j/2\).
The constant coefficient is a principal unit. The same
bounds hold on the original field in its own scale.
Thus each positive scalar height is \(<(b-j)/2\).
On the quadratic midpoint of grade \(\lceil(b-j)/2\rceil\)
the scalar norm term is killed and its trace is ordinary,
so \(R_x=1\) as after \eqref{calc:149f}. The formal quotient is also
one by this localization, using the test offset realizing
its refinement on this midpoint. Equivalently the scalar
Gaussian perturbation \(\psi_K(-xN_{H/K}y)\) is one there,
with ordinary trace. In the common-field case the correction
is trivial at \(1+x/c\) by its rank-two unit bound, and
equals \(\kappa\) on ground elements. Hence in both ranges
the denominator from the test is exactly
\(\xi(V_{P_N})\kappa(G_{P_N}\ell_{P_N})\) over \(F\).
Only now take the cube. Write \(\xi_K,\kappa_K,\chi_K\)
for the norm pullbacks. On embedded arguments these give
the cubed values.

\proofstep{2}{Normalized compact and arithmetic root expressions}\hypertarget{proofstep:4404874}{} 

Let \(\nu=\theta(\chi_K\circ N_{D/K})\) and let
\(\Gamma_N=\Lambda(\chi\circ N)\) on the original compact
quartic. We use \(\omega\) for the common original quartic
central character. For a polynomial \(P_0\) with trace
\(\tr(P_0)=-[X^3]P_0\) put
\begin{equation*}
\fitmath{.987\linewidth}{B_{P_0}=
 \begin{cases}
 \psi_K(4p)& k>t,\\
 \psi_K(2\tr(P_0))/\omega(n)^3 & k<t .
 \end{cases}}
\end{equation*}
The original compact root divided by its reference and cubed is
\begin{equation}\label{calc:170c}
\fitmath{.86\linewidth}{\frac{B_{P_N}}{\Gamma_N(\mathcal U(\gamma))^3
              \xi_K(V_{P_N})\kappa_K(G_{P_N}\ell_{P_N})}.}
\end{equation}
This follows by \eqref{calc:105d}, \eqref{calc:149d} and the preceding test identity.
The upper factor \(\omega(n)^3\) comes from dividing \(Q\) by
\(n\). The upper scalar reference in \eqref{calc:105d} has exponent
eight and is one by \eqref{calc:86b}.

Choose \(f\) in \eqref{calc:167a} and divide it by the same divisor as
\(Q\) in \(\mathcal U\), calling the result \(f_0\).
Write \(r[f_0]=r(f_0(\beta))\). The corresponding normalized
arithmetic root over \(K\) is
\begin{equation}\label{calc:170d}
\fitmath{.86\linewidth}{\frac{B_P\,r[f_0]\delta[f_0]}{\nu(\mathcal U(\beta))
                  \xi_K(V_P)\kappa_K(G_P\ell_P)} .}
\end{equation}
In detail \eqref{calc:105e} and \eqref{calc:169a} give the joint arithmetic
integral. We apply the formal identity of \eqref{calc:108f}--\eqref{calc:109i}
as in \eqref{calc:120f}, with test presentation
\(G_P\ell_P(1+x_P/c)\). Its formal test factor is
\(\kappa_K(G_P\ell_P)\) by \eqref{calc:170b}. Below, division by
the actual source reference removes
\(r(\beta+q)^2\delta(q)^2\) and the two source arguments
\(\beta+q\). Above, division by the actual test reference
removes \(c^4\) in its argument together with the four
corresponding formal endpoints. Here its actual Gaussian
at \(c\) is the one at the quadratic midpoint, by the
ordinary law and the quadratic refinement there.
The ground factor at \(n\) on the source is
\(\theta(n)/\Delta_{D/K}(n)=\omega(n)^3\).
This gives \eqref{calc:170d} with exactly the indicated references.

\proofstep{3}{Cancellation of the full polynomial displacement}\hypertarget{proofstep:4407080}{} 

Set \(X_y=\mathcal H(-y)/P(-y)\). By \eqref{calc:168a},
\(vX_d\ge 2a-1/2+(M-D_0).\)
When \(M=D_0\), \(t\le4a-3/2\), so this exceeds \(t/2\).
When \(M\ge4a\), it exceeds \(M/2\). Thus
\(\xi_K(V_{P_N}/V_P)=\psi_H(cX_d)\).
For \(q\ne0\) the two scalar norm changes at \(d,q\) are
likewise ordinary. Also
\(\kappa_K\bigl((G_{P_N}\ell_{P_N})/(G_P\ell_P)\bigr)=1\).
Indeed for \(q=0\) the lower constant term error has order
at least \(5a/2\), and for \(q\ne0\) the error at \(q\)
has order at least \(2a+1/4\). After the division by
\(G\), every nonconstant coefficient change of the scaled
\(Z\) of \eqref{calc:149c} has order at least
\(2a-1/2+m|k-t|\) in degree \(m\ge1\), by expansion at
\(-q\) below and division by \(c^4\) above. This exceeds
\(2a\ge j\) since \(|k-t|\ge3/4\). Reduction in the
scaled quadratic basis is integral.

Multiply \eqref{calc:168b} along \(f_0\). The normalized list consists
of principal factors and a ground unit, by the choice of
dominant monomial in \eqref{calc:167a}. Equations \eqref{calc:167b}--\eqref{calc:167c} now give
\begin{equation}\label{calc:170e}
\fitmath{.86\linewidth}{\frac{\theta(\mathcal U(\beta))}
      {\Lambda(\mathcal U(\gamma))^3 r[f_0]\delta[f_0]}
  =\psi_H(dX_d)
     \begin{cases}
       \psi_K(-2qX_q)& k>t,\\
       \psi_K(2h_3)& k<t .
     \end{cases}}
\end{equation}
Below the scalar pullback adds
\(\psi_H(-qX_d)\psi_K(2qX_q)\) by norm transitivity.
Thus the source phase is \(\psi_H((d-q)X_d)=\psi_H(cX_d)\).
In the quotient of \eqref{calc:170c} by \eqref{calc:170d} the test
contributes \(\xi_K(V_P/V_{P_N})=\psi_H(-cX_d)\).
Above, \(q=0\) and the same cancellation leaves
\(\psi_K(2h_3)=B_P/B_{P_N}\). This proves equality
in both orders, without applying any ground scalar comparison
at the possibly nonground \(x_P\).

\proofstep{4}{Odd tame descent of normalized roots}\hypertarget{proofstep:4408827}{} 

In \cite[Theorems~4.2 and~4.9]{DeligneHenniart}
use the positive-depth larger input and the dimension-zero
difference of the smaller input with its dimension. The other
dimension-zero factor in 4.9 is the tame permutation minus
three. The depth losses sum to more than the larger slope
because the smaller slope is strictly smaller. Induction in
virtual dimension zero therefore identifies \eqref{calc:170d} with
the cube of the original arithmetic quotient.
To descend, first twist the smaller input by a tame and
unramified character so its determinant has two-power order,
compensating inversely on the larger input. This uses odd
residue multiplicative order and dimensions two or four.
The tensor is unchanged. The arithmetic quotient has
two-power order by 4.2. In the compact quotient the only
nonprincipal character argument below is the smaller
determinant at \(G\), and above it is the smaller determinant
at \(n\). The remaining unit values and additive phases have
two-power order. Cubing is injective on this group. Restoring
the already matched references gives the signed comparison
over \(F\), with conductors and Euler factors by unequal slopes.

To conclude, combine this relative comparison with
Propositions~\ref{calcs:D3.20} and~\ref{calc:146h}, the primitive
test bound \(3s>8b\) of \eqref{calc:153a} for \(b\le6e-1\), and
Proposition~\ref{calcs:D2.7}.
\end{proof}

\begin{proposition}[The closed midpoint of the lower comparison]\label{calcs:D3.26}
In the setting of \eqref{calc:155a}, retain \(s>4w\), \(A=w/4\),
\(3j\le b<4j\) and the least quartic increment \(a\). The signed
comparison extends to the lower equality
\begin{equation}\label{calc:171a}
\fitmath{.86\linewidth}{q=0,\qquad M=k=s/4=2j-A>t=b/2,\qquad
                    4(j-A)>2(w-a).}
\end{equation}
Consequently, at \(s=16e-3\) all signed tests agree for the
equal-increment family, and all primitive tests agree for both
families.
\end{proposition}
\begin{proof}
\proofstep{1}{Averaging at the closed midpoint}
Put \(B=j/2\). We use a reducible test to identify the last
source phase. This covers in particular \(w=3,\ s=16e-3,\ j=2e\)
when the test has smaller depth.

Here \(A<2j/5\) by \(s>4w\). In \eqref{calc:155c}--\eqref{calc:155d} we have
\(Y=j-A=2X,\ W=B+A/2,\ 3X+W=M\).
The test refinement and actual scalar quotient of \eqref{calc:155a}
remain valid. One has only \(h_x\le b-2j\), which suffices
since \(J=b-2j+1>h_x\) and \(h_x<2j\).
The ordinary cutoff \(v y>Y\) and residual domain
\(v y\ge X\) follow as there. On the latter the test trace
reaches intrinsic grade \(j\), its second increment is ordinary
since \(2X>(t-B)/2\), and the products and third coefficient
are killed by \(3X+W=M>t\). Also \(4X+B>t\).
Hence the test phase is exactly its Gaussian.

Write \(S=\Tr_{E/D}y,\ U=N_{E/D}y\). Both have
order at least \(Y\). The quotient of the source phase
by its Gaussian is exactly
\begin{equation}\label{calc:171b}
\fitmath{.86\linewidth}{\Omega(y)=Q_\theta(U)\,\psi_D(\beta S U).}
\end{equation}
Indeed use the polar identity on \(S+U\) in the refinement of
\eqref{calc:112a} and \(\Tr_{E/D}(y^2)=S^2-2U\).
The quotient depends only on \(y\) modulo orders \(>X\),
since the changes of \(S,U\) then have order \(>Y\) and
\(2Y=M-A\). Average the formal integrand over translations
of order \(\ge Y\). Its restriction to that ideal is additive
since \(2Y+W>M\). The test contributes one there, by
\(Y+A/2>(t-B)/2,\ 2Y>t-B\), and its polar against
\(v y\ge X\) is one since \(X+Y+W=M>t\).
By raw duality the average selects a single class modulo
orders \(>X\), independently of the test line. The same
average with \eqref{calc:171b} therefore shows that \(K_E/G_E\) equals
its value for \(c=0,\xi=1\) on the same quadratic field.

Take \(\alpha\) as in \eqref{calc:149b} and \(\kappa_D=\kappa\circ N_D\).
Using \eqref{calc:165g} at \(q=0\) and the matched scalar test by
\(\kappa\) gives
\begin{equation}\label{calc:171c}
\fitmath{.86\linewidth}{\frac{K_E}{G_E}
  =\frac{K_D(\theta\kappa_D,\beta)}{K_D(\theta,\beta)}
  =\frac{\psi_D(\alpha)}
         {\Lambda(1+\alpha/\beta)\,\kappa_D(1+\alpha/\beta)} .}
\end{equation}
In fact \(K_D(\theta,\beta)=G_D(\beta,u_D)\) by \eqref{calc:112a},
and in the scalar ratio the common factor
\(\kappa_D(\beta)^{-1}\) cancels. This is the correction to
the formal endpoint in \eqref{calc:154a}.

\proofstep{2}{The compact expression at equality}
Keep the two terms at equality in the comparison with
\eqref{calc:154a}. In its notation \(u=A,\ r+\delta+u=j\).
All the strict bounds for \eqref{calc:154d}--\eqref{calc:154e} and the ordinary
differential persist since \(r+3\delta+u>j\).
In \(\Delta\ell\) only the first degree can remain at order
\(j\), giving \(\alpha\Tr_D(\beta^{-1})\).
Indeed in degree two the change of the scaled trace square
gains at least \(r+j/2\) before the coefficient, in degree
three use \(r+3\delta+A>j\), and in degree four use \eqref{calc:149f}.
As \(2Y>j\),
\(\kappa(\ell_N/\ell_A)=\kappa_D(1+\alpha/\beta)\).
The source increment \(V=\alpha\beta/(\beta^2+p\beta+n)\)
agrees with \(\alpha/\beta\) modulo orders \(>Y\).
By \eqref{calc:171a} the correction of \eqref{calc:155b} is trivial at and above
\(Y\). Thus by true ordinariness above \(Y\)
\begin{equation*}
\fitmath{.987\linewidth}{\frac{\psi_D(\beta V)}{\Lambda(1+V)}
              =\frac{\psi_D(\alpha)}{\Lambda(1+\alpha/\beta)}.}
\end{equation*}
These are exactly the two factors in the compact quotient
relative to \eqref{calc:154a}, giving \eqref{calc:171c}. This proves \eqref{calc:171a}.

\proofstep{3}{Signed tests at \(s=16e-3\)}\hypertarget{proofstep:4415048}{} 

For \(s=16e-3\) every primitive quadratic core and all of
its translates match. Indeed the complement of \eqref{calc:153a} can
only have \(b=6e-1,\ k=s/4\). Then \(d=b/3,\ 2d-k=1/12\).
For a least increment \(j\ge1\), both applicable bounds
of \eqref{calc:156a} hold, since \(2/3<1\) and \(1/3<d/2\).
The hypotheses on \(s\) hold since \(j\le2e\) in the
strict case and \(j<2e\) for equal increments, with
\(s>6j+1\) in the latter case (the difference is integral).
The only smaller increment is \(a=1/3,\ w=1\).
For this last source apply the primitive calculation at the
end of Proposition~\ref{calcs:D3.10} in the original scale.
Write \(b_0=6e-1\) and set \(j_*=b_0/3,\ t_*=b_0/2\).
Here \(q=0,\ A=1/4,\ s>4w\), and
\[
 k-t_*=e-1/4>0,\qquad k=2j_*-1/12,\qquad
 k+A=2j_*+1/6.
\]
Thus \(M=k\) and \eqref{calc:155a} holds with \(j=j_*\).
In \eqref{calc:155b} we have \(H_*=1/12\) and
\(k-H_*=4e-5/6>w-a=2/3\). The extra condition for
the tame cubic is also satisfied since
\[
 2(k-t_*)+\min(a/2,j_*/2)=2e-1/3=j_*>j_*/4.
\]
This gives the signed comparison over \(F\).

For equal increments with \(w>3\) use \eqref{calc:159g}. At \(w=3\)
the only induced range left by Proposition~\ref{calcs:D3.6} is \(j=2e,\ M\le4e\).
We use \eqref{calc:155a} for \(M>s/4\), since \(M+A>2j\) and \eqref{calc:155b}
holds, and \eqref{calc:171a} at \(M=s/4\). For \(w=1\), Proposition~\ref{calcs:D3.6} again leaves only \(j=2e\)
and \(M\le4e\). The dominant height \(h=4e\) is covered
by \eqref{calc:155a}--\eqref{calc:155b}. Otherwise \(q=0\),
\(k=4e-3/4\) and \(A=1/4\). Since \(b\) is odd, \(t=b/2\)
is a half-integer. If \(t\le4e-3/2\), then
\(3j/2\le t<k\), \(M=k\) and \(2j-M-A=1/2\).
These are the hypotheses of Proposition~\ref{calcs:D3.37}.

Otherwise \(t=4e-1/2\), so \(M=t\) and \(M-k=1/4\).
Use the upper calculation \eqref{calc:181b}--\eqref{calc:181c}.
In its notation \(B=e,\ I=1/6,\ \delta=1/4\) and
\[
 d=2j-M-A=1/4,\qquad D_1=d<P_0=e-1/6,\qquad
 e-d+\delta=e>0.
\]
The calculation starts from \eqref{calc:112a} and the two true
midpoint refinements and is independent of the boundary
assertion under proof.
These cases prove the asserted boundary consequence.
\end{proof}

\subsection{Strict pairs and the maximal first break}

\begin{proposition}[Strict pairs below the largest relative breaks]\label{calcs:D3.27}
At \(s=16e-3\), the full signed comparison holds for every
strict closest-pair presentation satisfying
\begin{equation}\label{calc:172a}
\fitmath{.86\linewidth}{i<b',\qquad b'\le4e-1,\qquad w=2i+b'\le8e-3.}
\end{equation}
This includes both depth orders and all scalar translates.
\end{proposition}
\begin{proof}
We apply Proposition~\ref{calc:131} at \(K=4e-1\) and its compatibility with the
enhanced comparison. Indeed \(s>4K,\ s-2i>3b'\)
since \(w+2b'\le16e-5\). The primitive tests were settled
in Proposition~\ref{calcs:D3.26}. By Proposition~\ref{calcs:D3.6} only \(j=2e,\ 3j\le b<4j,\ M\le4e\)
remains. With the scalar moves of \eqref{calc:149a} the possibilities are
\begin{equation*}
\fitmath{.987\linewidth}{D_0=4e-3/4,\quad k=\max(D_0,h),\quad M=\max(k,t)=4e-\epsilon,
 \qquad \epsilon\in\{3/4,1/2,0\}.}
\end{equation*}
The middle value is the upper test \(t=4e-1/2\).
This is the complete division by depth order and scalar
presence. If \(w\le K\), then \(w\ge4\), and \eqref{calc:155a} applies
since \(M+w/4>4e,\ w-i\le4e-2<k-H_*\). Its scalar
condition is automatic at \(k=4e\).

Suppose \(w>K\), with the notation and gains of \eqref{calc:158b}--\eqref{calc:158e}.
Here \(1/4\le g=A-e\le e-3/4\) by oddness of \(w\).
The test quotient in \eqref{calc:155a} applies since \(A>e\)
and \(M>3e\), using \(u=e\) in \eqref{calc:154c}.
The source correction kills \(U_D^{8e-1}\) as in \eqref{calc:158a}.
This suffices for \eqref{calc:154b} when \(M\ge4e-1/2\), since
\(4(k-j+2(t-k)_+)\ge8e-1\), with the scalar norm
ordinary at \(k=4e\). When \(M=D_0\), \(t\le4e-3/2\).
Thus \(W_{\rm src}=\alpha\beta/(\beta^2+p_T\beta+n_T)\)
agrees with \(\alpha/\beta\) modulo grade \(8e+1\),
by denominator gain \(\min(D_0-t+e,2(D_0-t))\ge3/2\).
The correction at \(1+\alpha/\beta\) is one. Indeed in the
lower scalar test of height \(j\), the arithmetic residual
grade \(L'=\lceil(s-w)/2\rceil\ge4e\) already has ordinary
scalar trace and the second minor satisfies
\(2L'+2i>4j\). The third and fourth are killed too.
Both Tate phases therefore agree on this group and localize
there by the same ordinary grade. The arithmetic label is
ordinary at grade \(8e-3\) since \(w\ge4e+1\). This proves
the remaining \eqref{calc:154b}.

\proofstep{1}{Uniform gains on the joint centre}\hypertarget{proofstep:4418626}{} 

We give the changes to \eqref{calc:158a} for \eqref{calc:154a}. The minimum \(m_0\)
of \eqref{calc:158c} is always at least \(1/4\). For \(r\ge C\)
one has \(I<e,\ g\le I/2,\ m_0=g\) by \eqref{calc:148b}.
For \(r<C\) one has \(m_0=\min(e-r,e-C,g)\), also
for \(I=e\). Thus both sets of arguments have order at
least \(X+1/8\), since \(Y-X=(e-\ell)/2\).
The proof of \eqref{calc:158d} uses only the gains in \eqref{calc:148b} and
the domains of the two norm representatives. These are
unchanged, and \(M>3e\) makes \(M-2e>(M-e)/2\).
The stronger scalar bound is needed only at \(M=4e\).
In the localization following \eqref{calc:158d} use
\(M\ge A+2e,\ 3M-4(A+e)\ge3/4,\ 3M-3A-5e\ge e\).
The extra \(1/8\) makes the second source term and
\(4X+2W-A,\ 6X+W-e\) strict where equality was possible.
The source trace reaches \eqref{calc:131e}, and \(4Y+e>M\) by
\(2A<M\). Thus \eqref{calc:126d} holds in all three orders.

For \(R_0=g-e/2<0\) the norm has margin at least
\(-2R_0-\epsilon+2m_0\ge1/4\).
The cubic needs \(3m_0>g-2\ell+\epsilon\).
This follows at once for \(g-2\ell<0\). Otherwise \(r=C\):
for \(r>C\) one has \(2\ell=e-g\), while for \(r<C\)
one would have \(I<e,\ 2\ell=r>e/2\).
At \(r=C\) use \(m_0=g\), sufficient unless \(g=1/4\)
and \(q=0\). Then omit the absent third margin in \eqref{calc:158c}.
The other two are at least \(e-g\), since \(2\ell\le g\)
and \(\Gamma=2\ell\). This is sufficient as well.
Both scalar supplements vanish by \(M+e>2A+2f,\ M+e>A+3f\)
and \(D_0>4f\).

For \(R_0>0\), \(r<C,\ 2\ell=r\). Improve \eqref{calc:158e} to
\begin{equation*}
\fitmath{.86\linewidth}{v(x_*-x_a)\ge X+p/2,\quad x_a=d_1 r_d/z_E,\quad
 p=\min(g,e-r),\qquad v x_a\ge X+(e-C)/2 .}
\end{equation*}
For \(I<e\), \(p=I/2,\ \Gamma=I/2\), so the gain \(I\)
of \eqref{calc:127d} exceeds \(\Gamma_0+p=g\). At \(I=e\),
\eqref{calc:127g} gives at least \(g\ge\Gamma_0+p\).
In the representative test of \eqref{calc:148h} the other bounds
are \(p\le e-r,\ p\le g\), so both unwanted norms are
killed on the open test ideal. This gives the first estimate.
For the second use \eqref{calc:139c}, which gives second-minor gain
\(I\) in ground order. The character represented by \(d_1\)
is trivial on orders \(>-I/2\), so \(v d_1\ge-A+I/2\).

Put \(\lambda=M+v d\). The fourth norm needs gain
\(2R_0+\epsilon-\lambda\le2R_0+1/2\), since \(\lambda\ge3/4\)
when \(M=D_0\). The pure error gains \(2p\) with
\(p\ge R_0+1/2\), using \(I\le e-1/2\) or
\(I=e,\ g\le e-3/4\). The mixed terms gain at least
\(p+\Gamma\ge g\) and \(W-e\ge g\), with
\(g\ge2R_0+3/4\). The norm approximation to \(d^2\)
gains \(I>g\) in \eqref{calc:127d}, and at least
\(\min(C,e,2(e-r))=g\) in the proof of \eqref{calc:127f}.

For the cubic the required gain over \(3X\) is
\((g-r+\epsilon)/2\). If \(p=e-r\), then
\(p\ge g-r+\epsilon\), and the two arguments already
have order \(>X\). If \(p=g<e-r\), then \(I=e\),
\(g>e/2,\ e-C\ge3/4\). In this case
\(p+2(e-C),2p+e-C,3p\) all exceed \(g-r+\epsilon\).
The square approximation gains \(p\) in either case and
the approximant carries the extra \(3(e-C)/2\).
This identifies the joint supplements as in \eqref{calc:158e}:
for \(I<e\) the squared trace gains \(\Gamma_1+r=e\),
and for \(I=e\) use trace gain \(e\) and \(M+e>A+3f\).
Projection still uses \(D_0>4f\). Since \(w\) is odd
\(R_0\ne0\). This proves \eqref{calc:154a}, hence \eqref{calc:172a}.

At this point the strict pairs left at \(s=16e-3\) are
\begin{equation}\label{calc:172c}
\fitmath{.86\linewidth}{\begin{array}{ll}
 i=2e,\quad b'\in\{4e-1,4e\} & (S=3(4e-1)),\\
 i=2e-1,\quad b'=4e & (S=12e-1),\\
 i<2e-1,\quad b'=4e & (S>12e).
 \end{array}}
\end{equation}
Indeed the nonmaximal quadratic breaks are odd. On the first
line the relative arithmetic inducing break is \(4e-1\)
after at most an unramified cubic: a smaller least break
would give that same smaller compact break by \eqref{calc:134b}, and
in the primitive case \eqref{calc:129a} excludes a ramified tame cubic
since \(3\mid S\). The second line is primitive and the
third is induced with break \(4e\), by the same arguments
as before \eqref{calc:161a}.
\end{proof}

\begin{proposition}[Maximal first break at the second boundary conductor]\label{calcs:D3.28}
At \(s=16e-3\), every signed test agrees for a strict
closest-pair source with
\[
 i=2e,\qquad b'\in\{4e-1,4e\}.
\]
The assertion includes both induced and primitive relative blocks
and the entire scalar orbit.
\end{proposition}
\begin{proof}
Consider the first line of \eqref{calc:172c}. We prove every signed
ramified induced comparison. We use \(K=F\) if the relative block
is induced and the unramified cubic otherwise. The latter
choice follows from Proposition~\ref{calcs:D1.52}, \eqref{calc:129a} as in \eqref{calc:172c}, since the tame
cubic descends through the totally wild quadratic. Write
\(a=e,\ m_K=[K:F]\) and keep the notation of \eqref{calc:168a}--\eqref{calc:170a},
with \(m_K\) in place of every cubing exponent from tame
restriction. The data \(i,l,w,s,D_0\) are now
\(2a,4a-1,8a-1,16a-3,4a-3/4\), respectively. The change
from \eqref{calc:168a} is the spacing of the ground heights. Normalize
the additive character on the ground residue field by absolute
trace, so the same convention holds over \(K\). This can
always be done by unit rescaling, with the other characters
of the base field recovered by the matched determinants.

\proofstep{1}{The two leading residues}\hypertarget{proofstep:4424020}{} 

The bounds \eqref{calc:168a} still hold. In the notation of \eqref{calc:166c} the
relative trace \(p_N\) can have order \(-6a+1\) as well
as larger order. The norm change still has relative order at
least \(3a\) by \eqref{calc:149b} or \eqref{calc:104b}, and \(p_N-p\) has the
leading term \(\delta\) of \eqref{calc:166d} by the determinant. This
suffices for the degree-one bound without specifying its
leading coefficient. In degree two use
\(N p_N-N p=N(p_N-p)+\Tr(p\overline{p_N-p})\)
over the first quadratic field \(R_1/K\). The trace gains
\(a\) in ground order. By the proof of \eqref{calc:166e} the leading
residue of \(h_2\) is that of \(C=N_D d_1\), since there
\(N_{D/R_1}d^*\) agrees to leading order with \(-\delta\).
This does not require \(p\) to agree with \(-\delta\).

Choose \(\pi_D\) uniformizing \(D\), put
\(\pi_{R_1}=N_{D/R_1}\pi_D,\ \varpi=N_{D/K}\pi_D\), and let
\(\tau_L\) be the residue of the trace to \(K\) of
\(\pi_L^{-w_L}\), with \(w_L\) the wild different.
Write \(\phi(u)=(-1)^{\Tr_{k_K/\mathbf F_2}u}\).
We have
\begin{equation}\label{calc:173a}
\fitmath{.86\linewidth}{\overline{\varpi^{6a-1}h_2}
       =\overline{\varpi^{6a-1}C}
       =\tau_{R_1}^2/\tau_D^4,\qquad
       \tau_{R_1}=\overline{2/\varpi^a}.}
\end{equation}
Indeed evaluate \eqref{calc:131f} at \(y=\pi_D^{-2a}[y_0]\).
Only \(\Tr_{R_1/K}N_{D/R_1}y\) contributes
in the second minor. The character equality reads
\(\phi(\tau_D\overline{\pi_D^{6a-1}d_1}\,y_0)  =\phi(\tau_{R_1} y_0^2)\).
Take fourth powers of the resulting coefficient identity.
The last assertion follows by replacing \(\pi_{R_1}^{-2a}\)
by \(\varpi^{-a}\) in its trace, using the trace ideal.

\proofstep{2}{A ground list with one possible repetition}\hypertarget{proofstep:4425765}{} 

The normalized \(Q\) has no term of grade one by the
positive quadratic trace gain. Every grade from three onward
can be generated without grade one, using \(3,n-3\) in
\eqref{calc:107q} for \(n\equiv2\bmod4,\ n\ge6\), and \eqref{calc:107p} at
the end. A grade-two term can occur only if
\(q=0,\ t=4a-1/2\). Indeed a dominating scalar has gap
at least \(3/4\), and the same holds for a lower test.
In the exceptional order \(Q/n\) starts with \(X^2/n\)
after the constant. Match this term at \(\gamma\) by the
square of one factor \(1+t_0/X\), with
\begin{equation}\label{calc:173b}
\fitmath{.86\linewidth}{h_0=-v t_0=4a-1,\quad
  T_0=\overline{\varpi^{h_0}t_0},\quad
  b_0=\overline{\beta\pi_D^s},\quad
  n_0=\overline{\varpi^{8a-1}n},\qquad T_0^2=b_0^4/n_0 .}
\end{equation}
The choice is possible because \(t_0^2\) has the leading term of \(P_N(0)/n\), a ground
condition by perfection. Indeed the fourth powers of the two
coefficients have the same leading term as their norms.
Thus this choice is ground for arbitrary compatible
uniformizers. The linear term of the square is deeper by
the factor two.

For the resulting list \(\operatorname{wt}J\ge2\) in
\eqref{calc:167a}. Since \(X P_N'/X^4\) has weight at least \(8a-1\),
both error grades in \eqref{calc:167b} are at least \(8a\), sufficient
since \(8a>s-w,\ -s+(8a-2)+8a=1\).
The formal comparison in \eqref{calc:169a} uses this same grade \(8a\).

\proofstep{3}{The extra scalar phase}\hypertarget{proofstep:4427243}{} 

The only new lower endpoint in \eqref{calc:168a} is \(h_0=4a-1\).
At all smaller heights \(4L'_s>4h\) as required.
At \(h_0\) the other inequalities remain strict, including
both margins in \eqref{calc:122h} and \(vX_{t_0}>h_0/2\) by \eqref{calc:168a}.
Only \(4L'_s=4h_0\) is an equality. The fourth norm is
constant on translates by grade \(J_s=4a\), so the selected
coset is unchanged. On writing \(x=x_{t_0}+y\),
\(\partial y\ge L'_s=4a-1\), its mixed norm terms are killed
by \(3L+L'+w,\ 2L+2L'+4a,\ L+3L'+w>4h_0\).
The remaining Gaussian in \(y\) is the source quadratic
refinement \(Q_\theta^{(2)}\) of \eqref{calc:122c}, because
\(J_{4h_0}=L'_s\) and the cross term at the centre cancels
the scalar second minor. The extra phase is
\(\phi(T_0 y_0^4)\) on the residue
\(y_0=\overline{y/\pi_D^{L'_s}}\).
The polar of the refinement has coefficient \(\tau_D b_0\).
Translation by the residue \(u=T_0^{1/4}/(\tau_D b_0)\)
therefore multiplies the Gaussian by the inverse refinement
at \(u\). In the repeated factor only its square matters.
Since the double of the translating vector is in \(J_s\),
that square equals
\begin{equation}\label{calc:173c}
\fitmath{.86\linewidth}{\phi(\tau_D b_0 u^2)=\phi(\tau_D^{-4}/n_0).}
\end{equation}
Here use \eqref{calc:173b} and invariance under fourth powers.
Thus \eqref{calc:170e} has precisely the extra factor \eqref{calc:173c} in the
exceptional order and none elsewhere.

\proofstep{4}{The joint integral at the unscaled depths}\hypertarget{proofstep:4428698}{} 

We retain the notation of \eqref{calc:169a}, now with \(a=e\ge1\) and with
\(K/F\) trivial or unramified. Here \(R_1/K\) is the first
quadratic field, \(H/K\) the arithmetic test field, and
\(Q(X)=N_{H/K}(X+d)\) with \(d=c+q\). The test is induced
over the original field. As in \eqref{calc:169a}, \(b\ge3j\) is odd,
\(t=b/2\), \(q=0\) or \(h=-v q>\max(D_0,t)\), and
\(M=\max(D_0,-v d),\ \lambda=M+v d\). The list \(f\)
represents \(Q\) at the original compact coefficient.
In this paragraph \(\delta[f]\) denotes only the two factors
of \eqref{calc:122h} multiplied along that list. We prove
\begin{equation}\label{calc:173d}
\fitmath{.86\linewidth}{\frac{K_E(\Phi,z_E)}{G_E(z_E,U)\,\delta[f]}
  =\begin{cases}
    \psi_K([\tau_D^{-4}/n_0])&
      M=t=4a-1/2,\quad B=j/2<a,\\
    1&\text{otherwise}.
    \end{cases}}
\end{equation}
Here \([\ ]\) lifts a residue element, \(\psi_K([u])= (-1)^{\Tr_{k_K/\mathbf F_2}u}\),
\(\tau_D=\overline{\Tr_{D/K}(\pi_D^{-w})}\),
\(\varpi=N_{D/K}\pi_D\) and
\(n_0=\overline{\varpi^{8a-1}N_{H/K}c}\) in the exceptional
row. That row comes from the pure fourth power of the error in
approximating the centre. It is the unique odd half-integral
depth strictly between \(D_0\) and \(4a\).

Retain \eqref{calc:169b} with \(1/2\le B\le a\). In particular
\(r_1=B/2\) if \(B<a\). In all cases
\begin{equation}\label{calc:173e}
\fitmath{.86\linewidth}{r_1\le a/2-1/4,\qquad p'=f_0-r_1\ge a/2,\qquad
       p=\min(p',A+f_0-2B)\ge a/2 .}
\end{equation}
For \(B<a\) use \(B\le a-1/2\). At \(B=a\) both quadratic
characters have break \(2a\). They agree on \(U_K^{2a}\).
Indeed the norms of the ground units \(1+\varpi^a[u]\)
give the residue hyperplane \(u^2+\overline{2/\varpi^a}\,u\)
in grade \(2a\). Both nontrivial characters on that grade kill
this hyperplane. Their product therefore has break at most
\(2a-1\) if ramified, unchanged on restriction to \(R_1\)
by the subgroup theorem below \(2a\). This restriction
defines \(R_1H/R_1\). The same bound on \(r_1\) includes
the unramified and split cases. Hence \(r_1<f_0\) and
\(2\ell=r_1,\ \Gamma=\Gamma_0=a+r_1-B\) as in \eqref{calc:169b}.

Take \(X'=X+1/4\) if \(M=D_0\) and \(X'=X\) otherwise.
In the former case \(\lambda\ge3/4\), since the largest
odd half-integer below \(D_0\) is \(4a-3/2\).
In the latter case \(M\ge4a-1/2\).
Thus the three margins \(p',\lambda,A+f_0-2B\) in \eqref{calc:127b}
give \(v x_*,Y\ge X'\) and \(X'\ge a/2\). Both estimates
of \eqref{calc:169c} hold. Indeed the test on \(v y>(M-A)/2\)
uses \(2\Gamma\ge A-B\) for \(B<a\), and at equality
\(\min(r_1+\min(f_0,a-r_1),2f_0-r_1)\ge f_0=A-B\).
Keep both norm representatives of \eqref{calc:157f}.

The trace estimate and \eqref{calc:169d} now follow by the same product
and polar bounds. In particular \(M-2a+1/4>(M-B)/2\)
since \(M\ge4a-3/4,\ B\ge1/2\), and this bound exceeds
\(M/2\) when a scalar is present. For the localization in
\eqref{calc:169e}, \(2X'>(M-A)/2,\ 4X'>M/2\), and
\(3X'+W-B>(M-B)/2\). The five error bounds of \eqref{calc:169a}
exceed \(M\). Indeed at \(M=4a-1/2\), \(X'=a/2\)
and the bounds \(4X'+2W-A,6X'+W-f_0,8X'\)
have margins at least \(1/4,1/2,1/2\), respectively,
while \(5X'+W-M\ge a/2+1/4\) and \(A>B\).
All these margins increase with \(M\) in this range.
At \(M=D_0\) the depth is smaller and \(X'=a/2+1/8\)
larger than at the endpoint just checked. The source trace
reaches grade \(2a\), and on \(v y\ge Y\) use
\(3Y+W>M\) and
\(4Y+B+\lambda-M=M-2A+B-r_1+\lambda>0.\)
Keeping \(\lambda\) here covers the smallest test break.
Consequently \eqref{calc:169e} holds without alteration.

\proofstep{5}{Substitution in the cube and the fourth norm}\hypertarget{proofstep:4432360}{} 

Write \(x_a=d_1r_d/z_E\). For \(B<a\) we have
\(p=p'=a-r_1-1/4\). The gain required in the cube
above \(3X\) is
\((A+3f_0-r_1-M)/2 .\)
At \(M=D_0\) this equals \(p'/2\), while the change
from \(x_*\) to \(x_a\) gains at least \(p'/2+1/2\)
since both arguments have order at least \(X'\).
At \(M\ge4a-1/2\) it is strictly below \(p'/2\).
The square approximation gains \(\Gamma>p'\).
The resulting cube therefore has exponent
\(-d_1^3 d r_d/(3z_E^2)\).

For \(B=a\) use instead
\begin{equation*}
\fitmath{.987\linewidth}{x_b=\frac{r_d(d_1-d_H(1))+d_H(q)}{z_E}.}
\end{equation*}
Its difference from \(x_*\) has order at least \(X+p'/2\)
by the first line of \eqref{calc:169c}, and \(v x_b\ge X'\) by \eqref{calc:173e}.
The same strict change bound applies with \(p'\).
All terms in the expansion of \(z_E x_b^3\) are products from
\(D,H\) of orders at least \(3X-M\), since \(r_d\in D\).
Tracing gains \(A+B\) and
\(3X+A+B-M=(M-3a+1)/2>0\). Thus the cube is trivial.
In both cases the projection in \eqref{calc:125c} has precision \(a\),
using the logarithmic derivative bound at grade \(8a\).
The last squared comparison of \eqref{calc:169a} is unchanged:
\(2v(S-S')\ge D_0+a>A+3f_0\), with \(S'=0\) at
\(B=a\). This proves equality of the cubic phases.

For the fourth norm the gain needed above \(4X\) is
\begin{equation}\label{calc:173f}
\fitmath{.86\linewidth}{M-\lambda-B-4X=6a-1-M-\lambda
                         -B\le 2a-B-1/2 .}
\end{equation}
Equality requires \(M=t=4a-1/2\). At \(B=a\) replace
\(x_*\) first by \(x_b\). The odd changes gain
\(W-B\ge a-1/4\), the second change gains
\(p'+\Gamma=a-1/4\), and the fourth gains
\(2p'\ge a\). All are strict in \eqref{calc:173f}. The relative
change \(x_b/x_a-1\) is a sum of products from \(D,H\)
of orders at least \((a-1/2)/2\), by the bounds of \eqref{calc:157f}.
Its second coefficient gains \(a\) above twice this lower
bound, its odd coefficients gain \(W-B\), and its pure
fourth power gains \(2a-1\) above order zero.
Thus this further change is strict as well. These expansions
are valid on a product since \(x_a\) has the same order
on both factors, as does \(x_b\). The approximation
of \(N_{E/H}r_d\) by \(d^2\) has relative precision
at least \(\min(f_0,a,2(a-r_1))\ge a-1/4\) by \eqref{calc:127f}.

For \(B<a\), replacing \(x_*\) by \(x_a\) gives gains
\(W-B,\ p'+\Gamma=2a-B-1/4,\ 2p'=2a-B-1/2\).
Only the last can give equality. The norm approximation \eqref{calc:127d}
gains \(2a-B\). Consequently the substituted norm is always
\(\psi_H(-C d^3/P(-d))\), precisely the norm part of
\(\delta[f]\) by \eqref{calc:167c} and the logarithmic derivative bound.
Only \(\psi_H(-c N_{E/H}(x_*-x_a))\) in the first row of
\eqref{calc:173d} remains to be evaluated.

\proofstep{6}{The leading coefficient of the centre error}\hypertarget{proofstep:4435149}{} 

Assume that row, so \(q=0,\ j<2a,\ b=w=8a-1\) and
\(M=w/2\). The quadratic step \(E/D\) is totally ramified
of break \(j\), by the two strict break comparisons in
\eqref{calc:148b}. Choose \(\pi_E\) uniformizing \(E\), with
\(\pi_D=N_{E/D}\pi_E,\ \pi_H=N_{E/H}\pi_E\) and
\(\varpi=N_{E/K}\pi_E\). For a totally ramified step
\(L/J\) write \(\tau_{L/J}=\overline{\Tr_{L/J} (\pi_L^{-w_{L/J}})}\), where \(w_{L/J}\) is the wild
different. Omit \(J\) if it is \(K\). These residues are
nonzero by consecutive trace ideals. We have
\begin{equation}\label{calc:173g}
\fitmath{.86\linewidth}{\tau_E=\tau_D\tau_{E/D},\qquad
      \tau_{E/D}^{4}=\tau_H .}
\end{equation}
The first identity follows by transitivity since
\(8W=2w+j\) and \(\pi_E^2/\pi_D\) is a principal unit.
For a quadratic step of break \(j\), the residue map of the
norm on grade \(j\) is \(u\mapsto u^2+\tau_{L/J}u\).
Indeed \(\pi_J=N_{L/J}\pi_L\), and after dividing the
trace term by \(\pi_J^j\) its residue is
\(\tau_{L/J}u\) by the trace ideal. The quadratic character
on that grade therefore has coefficient \(\tau_{L/J}^{-2}\)
in the absolute trace pairing. Now
\(\omega_{E/D}=\omega_{H/K}\circ N_{D/K}\), and the
quartic norm on grade \(j\) induces \(u\mapsto u^4\)
since \(2j+4a>4j\) and the odd terms gain \(w\).
This proves the second identity by Frobenius invariance.

Put \(D_1=L-d_1r_d\), \(u=\overline{r_d\pi_E^{2w}}\)
and \(D_* =\overline{D_1\pi_E^{3w+j}}\), defined by
\eqref{calc:169c}. Then \(u^2=\overline{c\pi_H^w}\) and
\(u^4=n_0\). Here and below the leading residues of compatible
uniformizers agree under norm since the extensions are totally
wild. Evaluate \eqref{calc:127b} at \(v y=(M-A)/2=w/8>Y\).
The source norm is trivial by the extra \(M-D_0=1/4\).
The replacement by \(T_2(r_d y)\) is strict because
\(2\Gamma-(A-B)=1/4\). For \(x=r_d y\) we have
\(v x=-A/2\), so \(2v T_1(x)\ge A+r_1-2B>0\).
Its trace to \(D\) has order \(>-A/2\) since
\(\ell>0\). In \eqref{calc:148h} the only remaining term after
subtracting the representative \(d_1 r_d\) is exactly
\(\psi_E(D_1 y)=\psi_D(N_{E/D}(r_d y)).\)
Writing \(y_0=\overline{y/\pi_E^w}\), the two residue
exponents are \(\tau_E D_* y_0\) and \(\tau_D u^2 y_0^2\).
Thus \(D_*=\sqrt{\tau_D}\,u/\tau_E\).
The leading residue of \((x_*-x_a)/\pi_E^{w-j}\) is
\(D_*/u^2\), since \(z_E/c\) is principal. The last
norm phase therefore has residue exponent
\begin{equation*}
\fitmath{.987\linewidth}{\tau_H u^2(D_*/u^2)^4
          =\frac{\tau_H\tau_D^2}{\tau_E^4u^2}.}
\end{equation*}
Its square is \(\tau_D^{-4}/n_0\) by \eqref{calc:173g}.
The absolute trace is unchanged on squaring. This proves
\eqref{calc:173d}. The value is independent of the auxiliary compatible
uniformizers. Indeed replacing \(\pi_D\) by a unit multiple
of residue \(v_0\) multiplies \(\tau_D\) by \(v_0^{-w}\)
and \(n_0\) by \(v_0^{4w}\).

\proofstep{7}{The residual sign at exceptional upper depth}\hypertarget{proofstep:4438069}{} 

Apply \eqref{calc:154a} over the original field first, as in \eqref{calc:170a}.
This is valid also for \(t>k\) in the small test range,
because the enhanced source has \(i/2=a>2j-k\).
Equation \eqref{calc:170b} is unchanged. The polynomial increment \(X_d\)
is ordinary: at \(M=D_0\) use \(t\le4a-3/2\), and at
\(M\ge4a\) use the old bound. At \(M=t=4a-1/2\) the
degree-two bound is \(2a\), the linear bound is \(2a+1/2\),
and the others are higher than \(t/2\) as well.
The change in \(G\) is still killed by \(\kappa_K\).
In the lower normalized polynomial the gap is at least
\(1/2\). Even-degree changes have order \(>2a\) and the
linear term gains \(j/2\) in the constant after reduction.
Above, outside the exceptional depth, the gap exceeds \(1/2\).

At the exceptional upper depth the only possible change of
the constant through order \(2a\) comes from \(h_2/c^2\).
Indeed \(h_3/c\) is a pure inverse coefficient, and the
other terms are deeper. The constant of \(1/c^2\) is
\(-1/n\). The resulting quadratic character is one for
\(j<2a\). At \(j=2a\), by \eqref{calc:173e} and the norm calculation
of \eqref{calc:173g}, its coefficient on grade \(2a\) is
\(\tau_{R_1}^{-2}\). Hence \eqref{calc:173a} gives
\begin{equation*}
\fitmath{.987\linewidth}{\kappa_K(\ell_{P_N}/\ell_P)
            =\phi(\tau_{R_1}^{-2}\overline{\varpi^{6a-1}h_2}/n_0)
            =\phi(\tau_D^{-4}/n_0).}
\end{equation*}
Thus the repeated scalar factor \eqref{calc:173c} cancels the joint
factor \eqref{calc:173d} for \(j<2a\), and the quadratic character
of the test constant for \(j=2a\). This accounts for the
whole residue in both cases. All other cancellations and
the actual references are \eqref{calc:170a}--\eqref{calc:170e} with the odd power
\(m_K\). Descent as in the proof of Proposition~\ref{calcs:D3.25}
now gives the signed comparison over \(F\).
\end{proof}

\begin{proposition}[The primitive block with first break \(2e-1\)]\label{calcs:D3.29}
At \(s=16e-3\), the primitive relative family with
\(i=2e-1\), necessarily of relative compact break \(b'=4e\),
satisfies every signed comparison. In particular, all tests
induced from ramified quadratics and all their scalar translates
agree with sign.
\end{proposition}
\begin{proof}
Write \(s_{\rm old}=16e-3\) and \(i_{\rm old}=2e-1\) for the
original minimum Swan conductor and first break. The primitive
relative block of Proposition~\ref{calcs:D2.16} has relative Swan conductor
\(12e-1\), so \eqref{calc:140b} forces \(b'=4e\). Conversely a least
inducing break would be at most \(4e-1\) with three times
that break strictly less than \(12e-1\), contradicting \eqref{calc:134b}
when \(b'=4e\). Lower scalar moves preserve this alternative
as in \eqref{calc:170a}.

We use the cubic of \eqref{calc:166a}, again totally ramified by \eqref{calc:129a}.
The same descent of the tame extension from the first field
\(R/F\) gives \(K/F\), with \(R_1=RK\). We use \(a=e_1=3e\),
\(v=v_K,\ \partial=4v\), raw traces, and the polynomials,
coefficients, labels and normalized scalar endpoints of \eqref{calc:168a}.
For the arithmetic quartic \(D/K\) over \(R_1\) we now have
\begin{equation}\label{calc:174a}
\fitmath{.86\linewidth}{\begin{gathered}
 s=16a-9,\quad D_0=s/4,\quad i=2a-3,\quad l=4a-1,\\
 w=2i+l=8a-7,\quad s-w=8a-2,\quad
 \mathcal H=P_N-P=\sum_{m=0}^3 h_m X^m,\\
 \big(\partial h_m+(4-m)s\big)_{m=0}^3
      \ \ge\ (10a-6,\ 8a-7,\ 8a-2,\ 8a-5).
 \end{gathered}}
\end{equation}
Inequalities of tuples are componentwise. In the notation of
\eqref{calc:166c} the intrinsic \(R_1\)-orders of \(p,p_N\) are
\(-6a+4,\ \ge-6a+6\), respectively, by the two relative
breaks. The relative norm comparison still gives
\(v_{R_1}(u_N/u-1)\ge3a\) by \eqref{calc:104b} at the unchanged relative
Swan after restriction. Hence the constant change gains at
least \(2(3a+i)\) in quartic grades. In degree one the input
\(p\bar u\) has \(R_1\)-order \(-22a+13\) and its trace has
exact order \(-10a+5\). In degree two use the norm of \(p\)
and the gain \(2(3a+i)\) for the trace of \(u_N-u\).
In degree three the trace of \(p\) has order at least
\(-2a+1\). These are the four bounds of \eqref{calc:174a}.

\proofstep{1}{The normalized scalar identity and ground lists}\hypertarget{proofstep:4442457}{} 

We claim \eqref{calc:168b} with the present data. In Proposition~\ref{calc:131} take
\begin{equation*}
\fitmath{.987\linewidth}{K_0=4a-1,\quad G=4a-6,\quad H_0=6a-4,\quad
 \alpha=2a-3 .}
\end{equation*}
The minor and digit estimates \eqref{calc:131b}--\eqref{calc:131d} hold as written,
since \(\max b_{ij}=K_0,\ w=K_0+G\ge2G,\ G<4a\).
In particular \(d_1\) of \eqref{calc:131f} has
\(\partial d_1\ge-6a+4\). The grades \((I,L,J,L')\) are
\begin{equation}\label{calc:174b}
\fitmath{.86\linewidth}{(I,L,J,L')=
 \begin{cases}
 (6a-1,\,2a,\,4a,\,4a-1),&N=s,\\
 (6a+4,\,2a+4,\,4a+4,\,4a+4),&N=16a.
 \end{cases}}
\end{equation}
As in \eqref{calc:168a}, for $h>4a$ add \(2(h-4a)\) to each component of the grade vector
at $16a$. At \(N=s\) the margins of
\(4L+w,2L+L'+w,3L+w+G,2L+2L'+G\) over \(N\) are
\(2,1,2a-4,1\), respectively, and \(2L=J\).
Also \(2I+G>N,\ 4I>N\). The ground shifts below have
\(h\le4a-3\), so \(4L'>4h\), and
\(L+w,4L>2h\). The possible equality \(2L+G=2h\)
at the top lower height is strict for the second
minor since \(2h\equiv2\bmod4\) and the minor is ground over
\(K\). The grade vector at $N=16a$ satisfies the same strict bounds for
the scalar, including \(4L'>4h\). Thus \eqref{calc:122c}--\eqref{calc:122f}
apply. The two margins in passing to \eqref{calc:122h} are
\(N-3h-4a+1,\ 2N-6h-8a+2\), at least one and two,
respectively, on the ground list. All assertions here concern
the arithmetic coefficient, with no compact transfer.

For \(X_t=\mathcal H(-t)/P(-t)\) use \eqref{calc:174a} divided by four
and add \(m(D_0-h)\) below or \((4-m)(h-D_0)\) above.
The smallest lower gap is \(3/4\), so even the linear
term has order at least \(2a-1>h/2\). Above, the first
gap is \(9/4\), so the cubic term has order at least
\(2a+1\) at \(h=4a\), with at least unit growth thereafter.
The other terms satisfy the same strict ordinary test.
The two actual references and the virtual dimension zero
argument of \eqref{calc:168a} therefore prove \eqref{calc:168b}.

Take \(Q,f\) as in \eqref{calc:169a}, \eqref{calc:167a}, with the arithmetic test
coefficient over the original field. The scaled gap between
the source and \(d\) is at least \(3/4\), and the quadratic
trace gain for \(c\) is at least \(3/2\). If \(q\ne0\),
\(d=c+q\) has trace gain at least \(\min(a,3/2)\).
Hence after division by its dominant monomial the nonconstant
increments of \(Q\) have quartic grades at least six.
The only possible grade three in the normalized \(f\) comes
from one of the two lines, and vanishes in that grade by
evaluation at \(\gamma\), as in \eqref{calc:163b}. Thus
\begin{equation}\label{calc:174c}
\fitmath{.86\linewidth}{\operatorname{wt}J\ge6,\qquad
 \partial(f(\beta)/Q(\beta)-1),\
 \partial\big(\beta(f'/f-Q'/Q)(\beta)\big)\ge8a-1 .}
\end{equation}
Here use \eqref{calc:167a}, the minimum excess \(w\) in \eqref{calc:174a}, and
the scaled compact different \(8a-6\) for \(X P_N'/X^4\).
In particular all three comparisons of \eqref{calc:167b} hold with
minimum polynomial excess \(w\), since
\(8a-1>s-w\) and \(-s+2w+6=1\). This covers
\(\mathcal H\) and \(C X^2,\ C=N_{D/K}d_1\).
The formal character \(r\) agrees on \(f(\beta),Q(\beta)\)
as well. In \eqref{calc:118c} the bound on an odd increment of grade
\(n\), or a change of that grade, is
\(-s+n+2L_s+G=n-8a+3\). The upper translation uses
\(2a+4h-s\ge2h-6a+4\) for all integral \(h>D_0\), including \(4a-2,4a-1\)
when applying the formal argument over \(K\).
The ground character kills \(U_K^{2a}\) as in \eqref{calc:169a}.
Thus \eqref{calc:107p}--\eqref{calc:107q} give \(r(U_D^{8a-1})=1\).
The common square scaling for the formal identities is
unchanged.

\proofstep{2}{Square approximation in the last quadratic extension}\hypertarget{proofstep:4446112}{} 

We use all arithmetic notation of \eqref{calc:169a}, in particular \(H\)
for the test over \(K\), \(j,b,t=b/2\) scaled, \(B=j/2\),
\(M=\max(D_0,t,h),\ d=c+q,\ z_E=\beta+d,\ E=D\otimes_K H\),
\(\lambda=M+v d\). Write \(M_1=R_1\otimes_K H\) and put
\begin{equation*}
\fitmath{.86\linewidth}{\begin{gathered}
 I=a-3/2,\quad f_0=a-1/4,\quad A=I+f_0,\quad
 3/2\le B\le a,\\
 r_1=B/2\ (B<I),\qquad 0\le r_1\le B/2\ (B=I),\qquad
 r_1=B-I/2\ (B>I),\\
 2\ell=r_1,\quad W=A+\ell,\quad
 \Gamma=\Gamma_0=I+r_1-B,\quad f_1=f_0-r_1/2,\quad p'=f_0-r_1,\\
 X=(M-A-f_0)/2,\qquad Y=(M-W)/2,\qquad Z=M-W-X .
 \end{gathered}}
\end{equation*}
Indeed \(B>I\) forces \(B=a\) by the ground spacing,
and then \(r_1=a/2+3/4\). Thus \(r_1<f_0,\ p'\ge1/2\),
\(2r_1-B\le3/2\), and \(A+r_1\ge2B\) in all cases.
The two gains of \eqref{calc:148b} for the second minor are
\(\Gamma,2f_1\), with \(\Gamma\le I<f_0\).
The trace gain of \(E/M_1\) is \(f_1\), by the different
formula.

In this last quadratic extension choose \(r_d\) by the
uniformizer digits of \eqref{calc:127f}, applied directly to \(d\in M_1\).
This is possible on every component since \(f_1>0\)
and \(f_1\le v2\). Thus \(v r_d=v d/2\) and both
\(r_d^2,N_{E/M_1}r_d\) agree with \(d\) to relative
order \(f_1\). This choice gives
\begin{equation}\label{calc:174e}
\fitmath{.86\linewidth}{\begin{aligned}
 v(N_{E/H}r_d/d^2-1)&\ge\min(\Gamma+f_1,2f_1),\\
 v(T_2(r_d y)-dT_2(y))&\ge
    2v y+v d+\min(\Gamma+f_1,2f_1),\\
 v(L-d_1r_d)&\ge X-M+p'/2 .
 \end{aligned}}
\end{equation}
For the first line apply the quadratic norm through \(M_1/H\)
to the relative error. For the second line use \eqref{calc:127a}.
The first term uses the relative norm inside the trace to
\(H\), and the second term on each side separately gains
\(2f_1\). This avoids an estimate by \(2\Gamma\) alone.

For the third line let \(L\) be the additive representative
of \eqref{calc:127b}. Test on \(v y>Z-p'/2=(M-A)/2\), a threshold
at least \(Y\). The source norm and scalar term vanish,
using \(A+r_1\ge2B\) for the latter.
Replace \(d T_2(y)\) by \(T_2(r_d y)\), since
\(\min(\Gamma+f_1,2f_1)\ge\Gamma+p'=A-B\).
For \(x=r_d y\) one has \(2v x>-A+\lambda\),
so the relative norm over \(D\) in \eqref{calc:148h} is killed and
\(\Tr_{E/D}x\) reaches the domain of \(d_1\).
Also \(2v T_1(x)>A+r_1-2B+\lambda\ge0\).
The remaining character gives exactly the third line by
duality.

\proofstep{3}{Localization and the two supplements}\hypertarget{proofstep:4448589}{} 

There are two possible largest depths below \(4a\).
If \(M=D_0\) then \(\lambda\ge9/4\).
Otherwise the only such depth is \(M=t=4a-3/2\).
These follow from the ground spacing of the odd test
depth and the integral scalar height. Set \(X'=X+1/4\)
when \(M=D_0\), and \(X'=X\) otherwise.
By \eqref{calc:174e} and \(v d_1\ge-(A+f_0)/2\),
\(v x_*,\ v(d_1r_d/z_E),\ Y\ge X',\qquad x_*=L/z_E .\)
The first minor at \(x_*\) has order \(>(M-B)/2\)
by the test at \(u/z_E\) in \eqref{calc:148d}, with the three positive
margins \(A-B,I,2A-B\). At the centre and on \(v y\ge Y\)
we have
\begin{equation}\label{calc:174f}
\fitmath{.86\linewidth}{v T_2\ge2X+I-1/4=M-2a+1/4 .}
\end{equation}
For the approximant use the product estimate of \eqref{calc:148d}
at \(d_1/z_E\) with gain \(I\), and the second line
of \eqref{calc:174e}. The gains for the pure error and polar are at
least \(p'+\Gamma=A-B\) and \(W-B\) respectively,
both at least \(I-1/4\). On the second set use
\(2Y+\Gamma=M-f_0-B+r_1/2\).
In particular the second minor is ordinary at \(t\), since
\(M-2a+1/4>(t-B)/2\) in the three depth ranges just given.
For \(q\ne0\) its order exceeds \(M/2\).

For clarity \(X'\ge a/2\) reaches the source group of \eqref{calc:174b},
and \(2X'>(M-A)/2\), where the unadjusted \(2X\) would
give equality at \(M=D_0\). Substitution gives
\(3X'+W-B>(M-B)/2,\ 4X'>M/2\) and
\(\min(4X'+2W-A,\ 4X'+2W-B,\ 5X'+W,\ 6X'+W-f_0,\ 8X')>M .\)
We use \(\Gamma\ge W-B-f_0,\ 2(W-B)\ge W-f_0\) in degree six.
The ground second minor when needed is ordinary by \eqref{calc:174f}
and the first minor bound. On \(v y\ge Y\) both extra phases
are trivial since \(3Y+W>M\) and, by \(W=A+r_1/2\) and \(r_1\le B\),
\(4Y+B-M+\lambda=M-4a+7/2+B-r_1+\lambda\ge5/4\).
Thus the two translations of \eqref{calc:148a} give \eqref{calc:169e}.

For the fourth norm the required gain over \(4X\) is
\(M-\lambda-B-4X\le 2I-B+1/2 .\)
The odd terms, second and fourth terms in the change from
\(L\) to \(d_1r_d\) gain at least \(W-B,p'+\Gamma,2p'\)
respectively as in \eqref{calc:165f}. These exceed the displayed bound:
after subtracting \(2I-B\) they give
\(5/4+r_1/2,5/4,5/2+B-2r_1\), all at least one.
The first line of \eqref{calc:174e} suffices by the same inequalities.
Consequently the norm phase is \(\psi_H(-C d^3/P(-d))\),
which agrees with the ground presentation by \eqref{calc:174c}.

For the cubic the necessary gain over \(3X\) is
\((A+3f_0-r_1-M)/2\le p'/2\)
with equality only at \(M=D_0\). In that case the two
arguments already have the extra \(1/4\) above \(X\).
Thus \eqref{calc:174e} permits replacing the cube by
\(d_1^3 d r_d/z_E^3\), since \(f_1>p'/2\).
Put \(S'=\Tr_{E/D}(d r_d/z_E^2)\).

\proofstep{4}{Projection in the reciprocal basis}\hypertarget{proofstep:4451334}{} 

The direct projection at precision \(G\) in \eqref{calc:125c}
would be insufficient. We prove for the ground list
sum \(S\) of \eqref{calc:122i} that
\begin{equation}\label{calc:174g}
\fitmath{.86\linewidth}{\beta S^2\equiv\Tr_{E/D}
       \frac{\beta d^3}{(\beta+d)^4}
             \pmod{v\ge I+9/4}.}
\end{equation}
First, \(v(\beta^4/b_4-1)\ge I\) for the ground approximation
of \eqref{calc:122i} over \(K\). For any nonzero ground shift \(u\),
\begin{equation*}
\fitmath{.987\linewidth}{v\left(\frac{\beta u^3}{(\beta+u)^4}\right)
       \ge 9/4 .}
\end{equation*}
Indeed a lower shift has gap at least \(3/4\) and an upper
one at least \(9/4\). Thus the square expansion \eqref{calc:122i}
holds to order \(I+9/4\) by \eqref{calc:131d} and \(v2=a\).

Now project the logarithmic derivative \eqref{calc:174c} to
\(K\beta^{-3}\) in the basis \(1,\beta^{-1},\beta^{-2},\beta^{-3}\).
The projection preserves lower bounds by the four distinct
valuation classes, and \((8a-1)/4\ge I+9/4\).
Below, expand \(\beta/(\beta+u)\) in \(u/\beta\).
The first four terms already have basis exponents.
All later terms have order at least three, so powers of
\(\beta^4\) may be replaced there by \(b_4\) at the desired
precision. Above, expand instead in \(\beta/u\), where all
terms already have order at least \(9/4\). The projected
series selects the powers \((u/\beta)^{4m+3}\) below,
and \((\beta/u)^{4m+1}\) above, for \(m\ge0\).
Up to the indicated precision this is the series for
\(\beta u^3/(\beta+u)^4\): the coefficients agree modulo
two by \((1+T)^4\equiv1+T^4\bmod2\), and all its terms
have order at least \(9/4\). This argument handles signed
multiplicities as well.

For \(u=d,\bar d\) sum the two series before projecting.
Their coefficients are then in \(K\). In the lower case
the gap is at least \(9/4\). In the upper case the gap may
be \(3/4\), but every term gains \(B\ge3/2\) from the
test trace before replacing \(\beta^4\). This proves
\eqref{calc:174g}, using that the two logarithmic derivatives are
congruent by \eqref{calc:174c}.

When squaring \(S'\), the square approximation error gains
\(f_1\) before the trace to \(D\), and the trace gains
\(\ell\). Thus the error in \(\beta(S')^2\) has order at
least \(M-D_0+3\lambda+f_1+\ell=M-D_0+3\lambda+f_0\).
Doubled products gain \(a\) instead of \(f_0\).
Also \(v S\ge (D_0+9/4)/2,\ v S'\ge(M+3\lambda)/2\),
so the doubled cross term in \(\beta(S-S')^2\) is killed
at order \(>a-1/4\). Since \(M-D_0+3\lambda>0\),
\eqref{calc:174g} gives
\(2v(S-S')>D_0+a-1/4=A+3f_0 .\)
This is exactly the needed strict inequality by the bound
on \(d_1\). We have proved both assertions of \eqref{calc:169a}
in the present family.

\proofstep{5}{Both references and the test character}\hypertarget{proofstep:4454082}{} 

We use \eqref{calc:170a}. First remove the compact test over \(F\)
as in \eqref{calc:170a}. For \(3j\le b<4j\) both orientations are
possible. In original orders the minimum increment is
\(2e-1\), the wild different \(8e-2\), and
\(H_*\le3/4\) in \eqref{calc:154b}. Thus the enhanced law after
\eqref{calc:154f} applies for \(e\ge2\). When \(e=1\) the only
possible failure of the strict inequality
\(H_*<(2e-1)/2\) would have \(j_{\rm old}=2,\ q=0\).
But then \(6\le b_{\rm old}<8\) is odd, hence
\(t_{\rm old}=7/2>13/4\) and \(H_*=-1/4\).
This uses the upper identity of \eqref{calc:154a} with the common
fourth power divided out. For \(b\ge4j+1\) use the common
coefficient as in \eqref{calc:170a}.

The trace gains for \(P_N,P\) exceed \(B\), since
\(2a-3/2\ge B\) and \(A>B\). As in \eqref{calc:170b}, reduction
in \(1,c^{-1}\) gives \(v(x_{P_N}/c),v(x_P/c)\ge |k-t|+B>B\). The quadratic ratios are therefore one
by the true midpoint argument there. We use the cubed values
at the original ground arguments and the arithmetic
presentation over \(K\) as in \eqref{calc:170c}--\eqref{calc:170d}. In particular
below one divides by the square of the translated source
root, removing the endpoints at \(\beta+q\) twice,
and above one divides by the test root to the fourth
power, removing \(c^4\) and leaving \(\omega(n)^3\)
for the source division by \(n\). The scalar reference
of exponent eight remains one.

We verify all the displacement factors. For \(q=0,\ k>t\),
the gap is at least \(9/4\). By \eqref{calc:174a} the constant
change in \(P(-c)\), measured relative to the dominant
monomial, has order at least \((5a-3)/2\), and every
nonconstant change has order at least \(2a+1/2\).
These are \(>t/2\). They are also \(>j\), except for
the possible equality \((5a-3)/2=2a=j\) at \(a=3\).
That configuration has \(j_{\rm old}=2,\ b_{\rm old}\ge6\)
odd, so \(t_{\rm old}\ge7/2>D_{0,\rm old}\), a contradiction.
For \(q\ne0\) the gap \(h-D_0\ge9/4\) gives order
\(\ge2a+1+(h-4a)\) for every change, by expanding at
\(-q\) and scaling \(c\) to a unit. Thus these orders
exceed both \(j\) and \(h/2\), also at \(c=0\).

Above, \(q=0,\ t\ge4a-3/2\). At that first possible
height the changes in \(P(-c)/c^4\) in degrees \(0,1,2,3\)
of \(\mathcal H\) have respective orders at least
\begin{equation*}
\fitmath{.987\linewidth}{(5a-3)/2+3,\qquad 2a+1/2,\qquad
              2a+1,\qquad 2a-1/2 .}
\end{equation*}
Each grows at least as fast as \(t\) and exceeds \(t/2\).
Only the last can fail the strict test against \(j\).
It is a multiple of \(1/c\), so its constant projection
in \(1,c^{-1}\) is zero. In either orientation the
constant projection of the remaining terms preserves their
bounds by integral reduction in the scaled basis. This proves
\begin{equation}\label{calc:174h}
\fitmath{.86\linewidth}{\kappa_K(G_{P_N}\ell_{P_N}/G_P\ell_P)=1,\qquad
 \xi_K(V_{P_N}/V_P)=\psi_H(c X_d).}
\end{equation}
Here \(\ell_P,\ell_{P_N}\) are the constant coefficients
of the normalized test arguments, so the first identity
uses the constant projections of the full \(V_P,V_{P_N}\).

Finally \eqref{calc:174c} and \eqref{calc:168b} give exactly \eqref{calc:170e} on the
normalized list. Below the scalar norm adds
\(\psi_H(-qX_d)\psi_K(2qX_q)\), leaving
\(\psi_H(cX_d)\), exactly the test contribution of \eqref{calc:174h}.
Above the trace change is \(\psi_K(2h_3)\), giving
\(B_P/B_{P_N}\). This is equality of \eqref{calc:170c} and \eqref{calc:170d}.
The unequal slopes allow the dimension-zero tame induction
and two-power descent of Proposition~\ref{calcs:D3.25}, with the
same normalization of the smaller determinant. This settles
ramified quadratic inductions and their scalar translates.
The primitive test of Swan conductor \(6e-1\) lies just outside
\(3s_{\rm old}>8b_{\rm old}\) and is covered separately by
Proposition~\ref{calcs:D3.26}. Proposition~\ref{calc:146h}
supplies the remaining comparisons.
\end{proof}

\subsection{The maximal relative break}

\begin{proposition}[Maximal relative break with smaller first break]\label{calcs:D3.30}
Every signed comparison holds for strict closest-pair sources
with
\begin{equation}\label{calc:175a}
\fitmath{.86\linewidth}{s=16e-3,\qquad b'=4e,\qquad i\le2e-3.}
\end{equation}
Their compact presentation may be chosen with polynomial
\(P_*(X)=P(X)-aX^3\), where \(P\) is the polynomial of a true
arithmetic coefficient and \(a\) is the discriminant-character
coefficient of \eqref{calc:161a}.
\end{proposition}
\begin{proof}
Here \(i\) is odd and \(e\ge2\). Put
\(I=i/2,\ A=e+I,\ n=8e-1,\ D_0=s/4=4e-3/4\).
The relative Swan \(S=s-2i\) satisfies \(12e<S<16e\).
As in \eqref{calc:161a}, the block of
Proposition~\ref{calcs:D2.16} has an arithmetic line \(\theta\)
on \(D/R/F\), with relative break \(4e\) and first break \(i\).
Take its true coefficient \(\beta\) after the lower scalar moves,
and use the notation \(P,\delta,a\) of \eqref{calc:161a}, with \(v_Fa=-2e\).
The compact presentation may be taken at \(\gamma\) with
\begin{equation}\label{calc:175b}
\fitmath{.86\linewidth}{P_*(X)=P(X)-aX^3.}
\end{equation}
Indeed the relative arithmetic trace has \(R\)-grade at least
\(-6e+2\). In \eqref{calc:161c} the two degree-two
terms have ground orders at least \(-5e+1,-6e+3\), and the
degree-one term has order at least \(-10e+2\).
Their excesses are at least \(n\), so
\eqref{calc:116b} removes them, using a ground
multiple of the inverse root as a uniformizer.
The cubic excess is \(8e-3=n-2>4e+2i\).
The companion move preserves the compact type and its different.

\proofstep{1}{The second-minor representative and the test midpoint}\hypertarget{proofstep:4459911}{} 

Let \(d_1=d(1)\) be the representative of
\eqref{calc:131f}, and write \(E_D=e_{2,D/F}\).
For the test midpoint take \(q=0,\ j=1\),
\(t=M=4e-1/2\), \(E=D\otimes_F H\), \(z_E=\beta+c\),
and \(T_m=e_{m,E/H}\). Let \(L\) represent
\eqref{calc:127b}, set \(x_*=L/z_E\), and put
\(X_c=ac^3/P(-c)\). Then
\begin{equation}\label{calc:175j}
\fitmath{.86\linewidth}{T_2(x_*)\equiv E_D(d_1)/c
                     \equiv a/c\equiv X_c
                           \pmod{v>2e-1/2}.}
\end{equation}

The source norm-representative calculation uses only the two
breaks and \(i<2e\), independently of this test midpoint.
On \(J_0=1-2e-i\) the relative trace has positive
\(R\)-grade. Apply \eqref{calc:130b} to the additive
norm with coefficient \(\pi_R^i\), as in
\eqref{calc:162c} and \eqref{calc:166e}.
This gives \(d^*\) of quartic grade \(-4e-i\), with
\(N_{D/R}d^*\in-\delta U_R^{2e}\), and raw duality gives
\(v_D(d_1-d^*)\ge-2e-i\).
The error has relative ground order at least \(e/2\);
its relative norm therefore has precision \(e\), preserving
\(U_R^{2e}\). In particular
\[
 vd_1=-e-I/2,\qquad N_{D/R}d_1/(-\delta)\in U_R^{2e}.
\]
The relative trace of \(d_1\) has \(R\)-grade at least
\(\lceil-i/2\rceil>-2e\). The two terms of the quadratic
decomposition of \(E_D\) consequently give
\(E_D(d_1)\equiv-a\equiv a\pmod{v>-2e}\).

For the first congruence of \eqref{calc:175j} put \(B=1/2\) and use
\(r,\ell,\Gamma\) of \eqref{calc:148b}, so
\(0\le r\le1/4\), \(2\ell=r\), and \(\Gamma=I+r-B\).
Set
\[
 W=A+\ell,\quad X=(M-A-e)/2,\quad p'=e-r,\quad
 D_1=\min(\Gamma+e-\ell,2e-2\ell),\quad m=M-2e.
\]
The last-quadratic digit construction
\eqref{calc:174e} and the representative test of
\eqref{calc:183f}, with \(f=e\), give
\(x_a=d_1r_c/z_E\), \(vx_a\ge X\),
\(v(x_*-x_a)\ge X+p'/2\), and the minor substitution
with gain \(D_1\). These use
\(D_1\ge A-B\) and \(A+r\ge2B\) on the open ideal
\(vy>(M-A)/2\), including when the tensor product splits.
Here
\[
 D_1-I=\min(e-B+\ell,2e-r-I)>0,\qquad
 p'+\Gamma=I+e-B.
\]
Thus replacing \(T_2(x_a)\) by
\(cT_2(d_1/z_E)\) has error of order \(>m\).
The pure error \(T_2(x_*-x_a)\) has order at least
\(m+e-B>m\), and its polar with \(x_a\) has order
at least \(M-e/2-B>m\). Finally \(v(\beta/c)=1/4\).
Expansion of \(1/z_E\) at \(1/c\), with the product
estimates of \eqref{calc:148d}, therefore gives
\(cT_2(d_1/z_E)\equiv E_D(d_1)/c\pmod{v>m}\).
The coefficient bounds \eqref{calc:139c} give
\(v(P(-c)/c^4-1)\ge1\), hence \(X_c\equiv a/c\)
to the same precision. This proves \eqref{calc:175j}, including its sign.

\proofstep{2}{Signed comparison at \(s=16e-3\)}\hypertarget{proofstep:4462539}{} 

Under \eqref{calc:175a} we have \(u=4e-D_0=3/4\) and
\(e-I\ge3/2>u\). Thus the full-displacement comparison
\eqref{calc:191a} applies to the genuine relative
block on every scalar orbit, including the signed tame
descent for primitive tests. The companion move proved
above identifies its compact type with \eqref{calc:175b}, so it also
gives the comparison in that presentation.
\end{proof}

\begin{corollary}[Signed comparison through the first two boundary levels]\label{calcs:D3.31}
Let \(F/\mathbf Q_2\) be finite, and let \(s\ge16e-3\) be an odd
minimum Swan conductor. The correspondence of
Proposition~\ref{calc:146h} is a bijection on supercuspidal classes
preserving the determinant and all signed rank-one and rank-two
tests throughout each scalar-twist orbit. There is no further
restriction on the ramification index, residue degree or defining
field.
\end{corollary}
\begin{proof}
Proposition~\ref{calcs:D3.25} covers \(s\ge16e-1\). At \(s=16e-3\),
Propositions~\ref{calcs:D3.26}--\ref{calcs:D3.30} cover both source
families. Proposition~\ref{calcs:D2.28} already supplies the
bijection and the determinant. The new comparisons concern the
signs. In particular,
\eqref{calc:173c} and \eqref{calc:175j} are different corrections. At the equal
relative Swan \(S=3(4e-1)\) the last fourth norm changes the
scalar list. In \eqref{calc:175a} the quadratic test itself reaches the
middle grade. Both signs were evaluated over the original
field or recovered there by odd-degree descent.
\end{proof}

\subsection{Cancellation at the lower midpoint}

\begin{lemma}[Scalar second-minor cancellation for strict pairs]\label{calcs:D3.32}
Let \(i\) be the least increment of a strict pair and assume
\(s>4w\). For a least-break ramified quadratic induction of break
\(j\), with \(3j\le b<4j\) and \(s>4j\), retain the other
hypotheses of \eqref{calc:155a}. If a scalar dominates at height
\(M=h\), its strict scalar condition may be replaced by
\[
 0\le 2j-M<w/4,\qquad 2j-M\le i,
 \qquad 3j/2<M\le2j.
\]
The extra scalar second-minor phases then cancel in the signed
comparison.

At \(s=16e-5\) with \(e\ge2\), the full signed comparison holds
for strict pairs with \(w\le4e-3\) and for equal increments with
\(w=1\) or \(w\ge5\).
\end{lemma}
\begin{proof}
For the strict pair put \(I=i/2,\ A=w/4,\ B=j/2\) and \(t=b/2\).
With a dominating scalar \(M=k=h\), the bounds on its height give
\begin{equation}\label{calc:176b}
\fitmath{.86\linewidth}{g_0=4B-M<A,\qquad g_0\le 2I .}
\end{equation}
Here \(3B<M\le4B\). Since \(A<s/16<M/4\le B\)
and \(A>I\), the larger test break calculation applies.
It suffices to work with \(I\le g_0\), the part outside
\eqref{calc:155a}. In this range the untwisted source label is ordinary
at the required increment of order \(2X=M-2B\).
Indeed \(2(2X)=M-g_0>s/4-A\), and
\(w-i<M-g_0\) by \(w<s/4\) and \(g_0\le i\), so the kernel
argument following \eqref{calc:155f} applies. Only the scalar part of
its norm needs correction.

We use the notation \(z,z_E,Q,W_0,X,Y,V,W,L_D\) of \eqref{calc:159a},
now with \(A\) and \(I\) independent:
\begin{equation*}
\fitmath{.987\linewidth}{W=B+A/2,\quad L_D=B-A/2,\quad
 X=M/2-B,\quad Y=(M-A)/2,\quad V=(M-W)/2.}
\end{equation*}
The proof of \eqref{calc:155e} gives exactly \eqref{calc:159b}, since its last
use of the strict scalar inequality is the term \(qN_H T_2\).
That term vanishes on orders \(\ge V\) because
\(2V+I/2=M-B-A/2+I/2>M/2\).
The calculation \eqref{calc:159c} now gives
\begin{equation*}
\fitmath{.987\linewidth}{N_{E/D}L_\beta=-\alpha\beta(1+O(P_0)),\qquad
                  P_0=B-A+I/2,\qquad 0<P_0<L_D .}
\end{equation*}
Here \(O(P_0)\) has order at least \(P_0\).
Indeed the ground linearizer works on orders \(>B-I/2\)
by the second-minor gain \(I\), the trace gain \(A\)
and \(B>I\). Raw duality therefore gives relative precision
\(2B-A-(B-I/2)=P_0\). The other two statements in \eqref{calc:159c}
are unchanged, using \(s-w>4j-w\) since \(s>4j\).
On \(v y>Y-P_0/2>V\) the second term of \eqref{calc:157e}
is killed by the gain \(I/2\) over \(H\).
The two other representatives are valid there since
\(Y-P_0/2>(s/4-W)/2\) and
\(v T_1 y>M/2-P_0/2>(M-B)/2\).
This proves \eqref{calc:159d} with error of order \(\ge X+P_0/2\).
The same two translations give the extra phase at the centre.

For the next step it is important to use the strict dominance
of \(q\). For \(u\in H\), the second minor of \(u/z_E\)
gains strictly more than \(g_0/2\) over twice its order.
Indeed expand around \(u/q\). This first product has minor
\(6(u/q)^2\); all subsequent products have strictly greater
order and their pure minors gain \(I\ge g_0/2\). The polars
gain \(A/2>g_0/2\). This proves the assertion even at
\(g_0=2I\), and applies to \(d_H(q)/z_E\) and \(1/z_E\).
The pure error in \eqref{calc:159d} gains
\(P_0+I/2=B-A+I>g_0/2\).
Thus \eqref{calc:159e} follows, with the same costs \(B,e>g_0\)
for squaring the norm and the minor.

For the first substitution after \eqref{calc:159e} the polar and pure
gains are \(L_D+A/2=B\) and \(2L_D+I/2>B\).
Pass from \(z_E^2\) to \(Q\) at relative precision \(B\).
In replacing \(N_{E/D}L_\beta\) by \(-\alpha\beta\) the
two gains in \(D\) are \(P_0+A=B+I/2\) and
\(2P_0+I=2(B-A)+2I>g_0\).
In the last substitution use the product estimate just
proved at \(1/z_E\), whose minor when squared gains strictly
more than \(g_0\). This proves \eqref{calc:159f} in the present range.
As in the final computation of \eqref{calc:159a}, both sides therefore
have the identical factor
\(\psi_F(-q e_{2,D/F}(W_0))\) relative to the ordinary
differential. This proves \eqref{calc:176b}.

\proofstep{1}{Strict-pair and equal-increment tests at \(s=16e-5\)}\hypertarget{proofstep:4469065}{} 

Now let \(e\ge2\) and \(s=16e-5\), so \(s>12e\). For the strict
pairs in the statement, \(5\le w\le4e-3\),
so \(s>4w\), and Proposition~\ref{calcs:D3.6} leaves only \(j=2e,\ M\le4e\)
for induced tests. One has \(s>4j,\ M+A\ge4e\) and
\(w-i\le4e-4<4e-5/2\le k-H_*\).
Equality \(M+A=4e\) forces \(w=5,\ M=s/4>t,\ q=0\);
use \eqref{calc:171a}, whose kernel inequality is exactly the one
just checked. Otherwise use \eqref{calc:155a} and \eqref{calc:176b}, since a
dominating scalar has \(h\ge4e-1\) and \(4e-h\le1\le i\).

For a primitive core only \(b_0=6e-1\) can remain by \eqref{calc:153a}.
In \eqref{calc:155a} use \(j=b_0/3=2e-1/3,\ t=b_0/2\).
Then \(\delta=k-t\ge e-3/4\) and
\(2j-k\le7/12<A\). For a dominating scalar
\(2j-k\le1/3<i/2\). The kernel inequality holds as
above, and \(2\delta+\min(i/2,j/2)>j/4\).
This is the cubic comparison following \eqref{calc:155b}.
For equal increments \(w\ge5\) use Proposition~\ref{calcs:D3.33-28513-0}.
At \(w=1\) use the independent induced comparison in
Proposition~\ref{calcs:D3.38} and the tame descent of
Proposition~\ref{calcs:D3.40}. In particular, for \(j=2e\)
the height \(h=4e-1\), when dominant, gives
\(2j-M-A=3/4\) and uses the scalar refinement in
\eqref{calc:181b}.

For later use the following is an upper bound on the remaining
primitive tests, not an assertion of failure. At this same
level for \(e\ge2\) the equal-increment case \(w=3\)
also matches every primitive test: \(s/4+3/4=4e-1/2> 2(2e-1/3)\), so \eqref{calc:157a} and \eqref{calc:159a} apply. For a strict pair
the possible exceptions to \eqref{calc:156a} have \(b_0=6e-1\)
and
\begin{equation}\label{calc:176d}
\fitmath{.86\linewidth}{\begin{gathered}
 (k,i)\in\{(s/4,1),(s/4,3),(4e-1,1)\}\\
 \text{or}\qquad(e,k,i)=(2,s/4,4).
 \end{gathered}}
\end{equation}
Indeed \(2b_0/3-k\) is \(7/12\) or \(1/3\).
For \(i<b_0/3\) the first inequality of \eqref{calc:156a} and oddness
of the nonmaximal break give exactly the indicated bounds.
For \(i\ge b_0/3\) one must have \(i=2e\), and the
second inequality has right side \(e+1/6\).
The families covered above can be omitted from this list.
\end{proof}

\begin{proposition}[The closed lower midpoint for equal increments]\label{calcs:D3.33-28513-0}
In the equal-increment setting of \eqref{calc:157a} with odd
\(s>12e\), the lower ramified induced comparison also holds when
\(q=0\), \(3j\le b<4j\), \(b/2<s/4\), and
\(s/4+w/4=2j\). Consequently, for equal increments with \(w=3a\)
and odd \(s>12e\), all signed comparisons hold on the scalar
orbit whenever \(s\ge16e-w\).
\end{proposition}
\begin{proof}
The midpoint argument of \eqref{calc:171a} also applies when \eqref{calc:112a} has
ceased to supply the scalar comparison. More precisely in
\eqref{calc:157a} with \(s>12e\) a ramified induced test with
\(3j\le b<4j,\ q=0,\ t<M=k\) satisfies the signed comparison
also at
\begin{equation}\label{calc:174j}
\fitmath{.86\linewidth}{M+A=4B .}
\end{equation}
Indeed \(M>3e\ge3B\) gives \(A<B\), so the entire
ramification calculation of the larger test break in
\eqref{calc:157a} applies. The two source supplements at the joint norm
are one by \eqref{calc:157b}, since \(M>3I,\ B>I\).
When \(w=1\) one can use \eqref{calc:171a} directly. Otherwise
\(K=\lceil w/2\rceil\) in Proposition~\ref{calc:131} works as in \eqref{calc:157a}.
At \(Y=j-A\) the source trace and norm are at the true
midpoint. The refinement \eqref{calc:122c} is valid there by \eqref{calc:131e},
with trivial cubic since \(3Y+A>M\). This is the exact
quadratic refinement used in \eqref{calc:171b}. Likewise the untwisted
integral at \(\beta\) is the formal Gaussian by \eqref{calc:122f}
at zero. The calculation on the closed layer therefore gives
\eqref{calc:171c} unchanged. Finally \(w<2j\) implies
\(4Y=4j-w>2j\ge 2K\). The kernel of Proposition~\ref{calcs:D2.10} gives precisely
the required equality of the labels from grade \(4Y\)
onwards. The test reduction and cancellation of \eqref{calc:171a}
now prove \eqref{calc:174j}.

To include equality in the bound \(s>16e-w\) of \eqref{calc:159g},
suppose \(s/4+A=4e\). Every primitive test
still has \(2j=2b/3<4e\), so the cubic argument of \eqref{calc:157a}
and \eqref{calc:159a} is strict. For an induced test the only equality
requires \(j=2e,\ M=s/4,\ q=0,\ t<M\) by the distinct
depths, just proved. All strict cases are exactly the
exhaustion in \eqref{calc:159g}.
\end{proof}

\begin{proposition}[Equal increments below the closed midpoint]\label{calcs:D3.33}
For \(e\ge2\) and \(s=16e-5\), every equal-increment source
satisfies all signed tests. In particular, the remaining source
of wild different \(w=3\) satisfies the lower comparison both
without a scalar and at the dominating scalar height \(4e-1\).
\end{proposition}
\begin{proof}
It remains to treat \(w=3\) for equal increments. The
argument uses the relative norm to the source even for a
dominating scalar. It accounts for the first change of the
stationary point when a quadratic test approaches the source.

Let \(e\ge2,\ s=16e-5,\ D_0=s/4,\ A=w/4=3/4\).
By \eqref{calc:176d}, Proposition~\ref{calcs:D3.6} and \eqref{calc:155a} the remaining tests are induced,
of least break \(j=2e\), with \(3j\le b<4j\). Put \(B=j/2\),
\(t=b/2\). After the scalar moves of \eqref{calc:149a}, if \(t>D_0\)
and dominates, then \(t\ge4e-1/2\) and \eqref{calc:155a} applies.
The scalar height \(4e\) is covered there too.
The complete range left has
\begin{equation}\label{calc:177a}
\fitmath{.86\linewidth}{\begin{gathered}
 z=\beta+q,\quad \nu=\theta(\chi\circ N_D),\quad
 M=-v z>t,\qquad \delta=M-t,\qquad g=2j-M-A,\\
 \begin{aligned}
 M&=2j-5/4,\quad g=1/2,\quad \delta\ge1/4 &&\text{if } q=0,\\
 M&=2j-1,\quad   g=1/4,\quad \delta\ge1/2 &&\text{if } q\ne0.
 \end{aligned}
 \end{gathered}}
\end{equation}
The coefficient \(q\) is ordinary for \(\chi\), trivial at
zero in the usual convention. These cases follow from integral
scalar heights and odd half-integral test depths. In particular
\(\delta\ge g/2\). We use \(D,H,E=DH,\kappa,\alpha,c,p,n\)
as in \eqref{calc:155a} with \(c\) the true arithmetic test coefficient.
Write
\begin{equation*}
\fitmath{.987\linewidth}{V=\frac{\alpha z}{z^2+pz+n},\qquad V_0=\alpha/z,\qquad
 X=M/2-B,\quad Y=(M-A)/2=2X+g/2,\quad W=B+A/2 .}
\end{equation*}
The correction to \eqref{calc:154a} will be
\begin{equation}\label{calc:177b}
\fitmath{.86\linewidth}{{\frac{K_E(\Phi,z+c)}{G_E(z+c,U_{\rm off})}
       =\frac{Q_\nu(V)}{\kappa_D(1+V_0)},\qquad
   Q_\nu(u)=\frac{\psi_D(zu)}{\nu(1+u)},\quad
   \kappa_D=\kappa\circ N_D .}}
\end{equation}
As always \(U_{\rm off}\) is the sum of the three formal offsets.

\proofstep{1}{Actual source and test refinements}\hypertarget{proofstep:4475977}{} 

On \(v u\ge2X\) the source refinement \(Q_\nu\) is exactly
the formal quadratic refinement with coefficient \(z\) and
offset \(u_D+u_q\). Indeed the starting grade of \eqref{calc:112a} is
\((s+1)/2-w=8e-5\le8X\).
For \(q\ne0\) one has \(2X=j-1\). The trace reaches the
ordinary scalar range since \(2X+A>M/2\), as do the other
norm increments. The third and fourth terms are killed by
\(6X+A>M,\ 8X>M\). Retaining the second term gives precisely
the scalar quadratic refinement by the trace-square identity.
In particular the polar on this whole domain is
\(\psi_D(z u_1u_2)\).

For \(v y\ge X\) write \(S=\Tr_{E/D}y\),
\(U=N_{E/D}y,\ T_m=e_{m,E/H}(y)\).
The trace gains of \eqref{calc:155c} give \(vS\ge Y,\ vU\ge2X\)
and \(v_H T_1\ge\lceil 2X+A\rceil=\lceil j-g\rceil=j\).
The test refinement on grade \(j\) in \eqref{calc:155a} therefore
applies. The second increment has order at least
\(2X+1/4>(t-B)/2\). The product \(T_1T_2\) is killed
since \(3X+W+1/4>t\), and \(4X+B>t\) kills \(T_4\).
Only the cubic can survive since \(3X+W=M-g/2\).
Newton's identity replaces \(T_3\) by the trace of \(y^3/3\),
using the product bound and \(3B+B>t\).
The ratio of actual and formal integrands on the residual
domain is consequently
\begin{equation}\label{calc:177c}
\fitmath{.86\linewidth}{\Omega_c(y)=Q_\nu(U)\,\psi_D(z S U)\,\psi_E(-cy^3/3).}
\end{equation}
For the source use \(Q_\nu(S+U)/Q_\nu(S)\) as in \eqref{calc:171b}.
The last factor is one unless \(\delta=g/2\).

The ordinary domain \(v y>Y\) and the localization to
\(v y\ge X\) follow by \eqref{calc:155d}. To see this directly the
trace to \(D\) has order \(>Y+B-A/2>M/2\), its norm
has order \(>M-A\), and the scalar second coefficient over
the ground field gains \(A\). The test trace is ordinary
and all its higher increments are killed. The same translation
applies to the formal phase. Here \(X+Y+W=M\).

\proofstep{2}{Shift of the stationary centre}\hypertarget{proofstep:4477905}{} 

The function \eqref{calc:177c} depends only on \(y\) modulo orders
\(>X+g/2\). Indeed on such a change \(S\) varies by order
\(>Y+g/2\), and \(U\) by order \(>2X+g\) using the
relative trace gain \(L_D=B-A/2>g/2\) in the cross term.
This kills the polar against \(U\) since \(4X+g=M-A\).
The refinement is one on changes of order \(>2X+g\)
by the true ordinary law and the scalar norm bounds. The
two remaining phases are unchanged by the same inequalities.

Average by translations \(v y'\ge 2X\). The formal phase is
additive on this ideal by \(4X+W>M\). Its test part is
trivial there since \(2X+A/2>(t-B)/2\) and
\(4X+1/4>t-B\). Its source part is
\(\psi_D(-z N_{E/D} y')\), because the trace to \(D\)
has order at least \(2X+L_D>M/2\).
Write this restriction as \(\psi_E(-L y')\). As in \eqref{calc:159c}
and \eqref{calc:176b}, with input \(z\) of depth \(M\),
\begin{equation}\label{calc:177d}
\fitmath{.86\linewidth}{vL=-M/2-B,\qquad
       N_{E/D}L=-\alpha z\,(1+O(B-1/2)).}
\end{equation}
Indeed \(4M-w>4j-w\) so \eqref{calc:130b} applies. The coefficient
\(\alpha\) represents \(\kappa_D\) on orders \(>B-1/4\)
by the second-minor gain \(1/2\), giving relative precision
\(B-A+1/4=B-1/2\). The closed ideal here lies inside
\(v y'>(M-W)/2\). It follows by raw duality that averaging
selects the class of
\(y_c=L/(z+c) \pmod{v>X+g/2}.\)
The ratio of the two normalized integrals is \(\Omega_c(y_c)\).
This uses the same average for the integrand because
\(2X>X+g/2\) and \eqref{calc:177c} is constant on those translates.

Write \(y_0=L/z\) and attach subscripts \(c,0\) to \(S,U\)
at these points. By \eqref{calc:177d}, \(U_c,V\) agree through order
\(2X+g\), as do \(U_0,V_0\), since \(B-1/2>g\) and
\(v2=e>g\). Thus the refinement quotient is
\(Q_\nu(V)/Q_\nu(V_0)\).
Moreover \(v(U_c-U_0)\ge2X+\min(\delta+B,2\delta)\)
and \(v(S_c-S_0)\ge Y+\delta\). Hence the change in the
mixed exponent is congruent in the raw character to
\begin{equation*}
\fitmath{.987\linewidth}{z(S_c-S_0)U_0
          =\Tr_{E/D}\!\left(
                    -\frac{c y_0 U_0}{1+c/z}\right).}
\end{equation*}
If \(\delta>g/2\) this is killed. At equality one may replace
\(U_0\) by \(y_0^2\) using the quadratic conjugation gain,
drop the denominator, and replace \(y_c^3\) by \(y_0^3\)
in the cubic. The resulting sum is \(-4c y_0^3/3\) inside
\(\psi_E\), killed since \(3X+W=t\). We obtain
\begin{equation}\label{calc:177e}
\fitmath{.86\linewidth}{\frac{\Omega_c(y_c)}{\Omega_0(y_0)}
                   =\frac{Q_\nu(V)}{Q_\nu(V_0)} .}
\end{equation}
For the trivial inducing line, apply \eqref{calc:165g}. The source integral at \(z\) equals its formal Gaussian by \eqref{calc:112a}.
The matched scalar tests at \(\chi\kappa,\chi\) give
\begin{equation*}
\fitmath{.987\linewidth}{\Omega_0(y_0)=\frac{K_D(\nu\kappa_D,z)}{K_D(\nu,z)}
             =\frac{Q_\nu(V_0)}{\kappa_D(1+V_0)} .}
\end{equation*}
At \(q=0\) this is \eqref{calc:171c}. Otherwise \(q+\alpha\) is an
ordinary coefficient for \(\chi\kappa\) and both scalar
heights are \(2j-1\), so their normalized scalar integrals
are one by the self-dual ordinary grade \(j\).
The common value at \(z\) cancels, and \(\mu_D\) kills the
unit at \(V_0\) by \(8X>2(w-1)\) in \eqref{calc:155b}.
This proves \eqref{calc:177b}.

\proofstep{3}{The test and the constant term}\hypertarget{proofstep:4481245}{} 

We use the compact coordinates of \eqref{calc:149b}.
In \eqref{calc:154c} put \(r=t-j,\ u=3/4,\ v_2=1/2\) for its three
parameters. The bounds \(v\Delta\ell\ge j-g\) and
\(v(x_i/c)\ge\delta+u\) give
\(v\Delta\ell\ge j,\ h_*\le b-2j\) by ground integrality:
\(t-\delta-u=b-2j+g\), with \(0<g<1\).
Also \(d_*\le j-2\delta-v_2<j\).
Thus the same test quotients agree on grades
\(j,b-2j+1\) by the proof of \eqref{calc:154e}, \eqref{calc:155a}.
The ordinary differential remains valid since
\(r+3\delta+v_2+u-j=2\delta+v_2-g>0\),
\(r+3\delta+3u>j\) and \(2r+\delta>t-j/2\).
For its test increment both \(j\) and \(r+2\delta+v_2\)
exceed \((b-j)/4\); for its scalar increment use
\(r+\delta+u=j-g>h_*/2\).
Retain the ground quadratic character instead of dropping it.
In \(\Delta\ell\) only the linear term
\(\alpha\Tr_D(1/z)\) can contribute through
order \(j\). The degree-two variation gains \(r+B\) before
its coefficient. In degree three the derivative \(3P^2-2N\)
in the scaled basis of \eqref{calc:149f} gains \(B\), and all higher
variations there gain at least \(2r\). The fourth-degree
bound of \eqref{calc:149f} is strict. Since \(\ell_A\) is principal
and \(4X>j\), this gives
\(\kappa(\ell_N/\ell_A)=\kappa_D(1+V_0)\).
The source correction kills the unit at \(V\) as well.
Consequently the exact compact quotient relative to \eqref{calc:154a}
is \(Q_\nu(V)/\kappa_D(1+V_0)\). It equals \eqref{calc:177b}, with
the same references. This proves the remaining induced comparisons.
Lemma~\ref{calcs:D3.32} and the argument leading to \eqref{calc:176d}
supply the other cases.
\end{proof}

\section{Passage across the midpoint}\label{sec:group-D3.34}\runningguide{Part \thepart\quad\S\thesection\qquad Passage across the midpoint}

We now compare the formulas obtained on the two sides of the
midpoint. The derivative identity handles induced tests, and odd
descent supplies the comparison for primitive tests.

\subsection{Equal increments and the smaller relative breaks}

\begin{proposition}[Equal increments on both sides of the midpoint]\label{calcs:D3.34}
Suppose \(s>12e\) is odd and \(s+w\ge16e-2\). In the
equal-increment alternative of \eqref{calc:140a}, all signed
comparisons hold on the scalar orbit. This includes quartics
with no quadratic intermediate field. The construction, inverse
and determinant are those of Proposition~\ref{calc:146h}.
\end{proposition}
\begin{proof}
The argument below explains why the two depth
orders behave differently. When the test is deeper the selected
class itself has higher valuation. When a scalar is deeper one
must allow for the second coefficient of its norm in choosing
how far to localize.

For \(s+w\ge16e\) use Proposition~\ref{calcs:D3.33-28513-0}.
If \(w=1\) and \(s+w<16e\), oddness forces
\(s=16e-3\), covered by Proposition~\ref{calcs:D3.26}. We may therefore assume \(w\ge3\) and
\begin{equation*}
\fitmath{.987\linewidth}{D_0=s/4,\quad A=w/4=3I/2,\quad I=a/2\ge1/2,\qquad
  0<4e-D_0-A\le1/2 .}
\end{equation*}
Here a different with \(w=2\) is impossible by the valuation
of the derivative of an Eisenstein quartic. In fact a contribution
of even wild order below \(4e\) cannot come from the odd powers,
and the quadratic term of the derivative calculation has the
factor \(2\). The exhaustion of \eqref{calc:159g} leaves only induced
tests with \(j=2e,\ B=j/2=e,\ 3j\le b<4j\).
Indeed every primitive test has \(2b_0/3\le4e-2/3<D_0+A\),
so \eqref{calc:157a} and \eqref{calc:159a} apply over the tame cubic. All induced tests
with \(M+A>4B\) are covered there as well.

We retain the notation of \eqref{calc:177a}--\eqref{calc:177d}, now allowing \(M=t\)
above the source. Write
\begin{equation*}
\fitmath{.86\linewidth}{k=\max(D_0,h),\quad M=\max(k,t),\quad
   \delta=|t-k|,\quad g=4B-M-A,\qquad 0\le g\le1/2.}
\end{equation*}
We have \(M>3B,\ A+g<B,\ e\ge2\).
In the lower order \(\delta\ge1/4\ge g/2\), with
\(\delta\ge1/2,\ g\le1/4\) for a dominating scalar.
In the upper order \(q=0,\ \delta\ge1/4,\ g\le1/4\).
These follow from integral scalar heights, odd half-integral
test depths and odd quarter-integral source depth.

\proofstep{1}{Required precision of the stationary class}\hypertarget{proofstep:4485553}{} 

Retain \(X=M/2-B,\ Y=(M-A)/2=2X+g/2,\ W=B+A/2,\ L_D=B-A/2\).
We apply Proposition~\ref{calc:131} with \(K=\lceil w/2\rceil\) as in \eqref{calc:157a}.
The source refinement is available at order \(2X\), since
\(8X=(4M-w)/2-2g\ \ge\ (s-w-K)/2.\)
The left side is integral. Its cubic is killed by \(6X+A>M\).
In the scalar case \(2X+A=j-g>M/2,\ 4X+I>M/2,\ 8X>M\),
so the scalar norm gives exactly the quadratic refinement there
as in \eqref{calc:177c}. The two supplements at the joint norm in \eqref{calc:157b}
are trivial by \(M>3B,\ B>I\). Also \(K_D(\nu,z)=G_D(z,u_D+u_q)\)
in the lower order. For \(q\ne0\), \eqref{calc:139c} and \eqref{calc:131f} give
\(v d(q)\ge-M/2-A+I/2=-M/2-I\) by testing on orders
\(>(M-I)/2\). The two margins in \eqref{calc:122f} are at least
\((M-3I)/2,\ M-4I\), both positive. At zero use \eqref{calc:122f} directly.

The localization to \(v y\ge X\) by the ordinary ideal \(v y>Y\)
works as in \eqref{calc:155d}, since \(A<B\). The test trace reaches
intrinsic grade \(\lceil j-g\rceil=j\). Its second coefficient
has order at least \(2X+I/2>(t-B)/2\), and
\(3X+W+I/2=M+(I-g)/2\). For the cubic reduction by Newton
we need strictness against \(t\), which holds also when \(M=t\)
since then \(g\le1/4<I\). The fourth term is killed by \(4X+B>M\).
Thus \eqref{calc:177c} holds in either order.

Set
\begin{equation*}
\fitmath{.987\linewidth}{R=\begin{cases}
 g & q=0,\\
 \max(g,(A+g-I)/2)&q\ne0 .
 \end{cases}
 \qquad P_0=B-A+I/2 .}
\end{equation*}
Then \(R<P_0<L_D\). Indeed \(B-A>g\), and when \(q\ne0\)
we have \(R\le I/2\). On orders \(>2X+R\), \(Q_\nu\)
is one. For the arithmetic line use \(2X+R\ge Y\);
for the scalar second coefficient use \(4X+2R+I\ge M\).
On changing \(y\) by order \(>X+R/2\), the norm \(U\)
changes by order \(>2X+R\), using \(L_D>R/2\) for the cross
term. The trace \(S\) changes by order \(>Y+R/2\).
Since \(4X+R+A\ge M\) and \(3X+W+R/2\ge M\), both the
polar and the last two phases of \eqref{calc:177c} are unchanged.

Average by the ideal \(v y'\ge Y-R/2\). It lies in
\(v y'>X+R/2\), and the formal phase is additive there by
\(2Y-R+W=M+L_D-R>M\). The test contribution is one,
using
\begin{equation*}
\fitmath{.987\linewidth}{Y-R/2+A/2>(t-B)/2,\qquad
       2Y-R+I/2+B=M+P_0-R>t .}
\end{equation*}
The source trace on this ideal has order at least
\(M/2+B-A-R/2\). This exceeds \((D_0-A)/2\), its ground
trace exceeds \(M/2\), and twice its order plus \(I\)
exceeds \(M\) since \(2(B-A)+I>R\).
Thus the formal restriction is exactly
\(\psi_D(-zN_{E/D}y')=\psi_E(-Ly')\).
By \eqref{calc:159c} with input \(z\) of depth \(k\),
\(vL=-k/2-B,\qquad N_{E/D}L=-\alpha z(1+O(P_0)).\)
Indeed \(4k>4j\), and the ideal is inside \(v y'>(k-W)/2\).
Duality therefore evaluates the quotient of integrals as
\begin{equation}\label{calc:177i}
\fitmath{.86\linewidth}{K_E/G_E=\Omega_c(y_c),\qquad
       y_c=L/(z+c),\qquad v y_c=X+(M-k)/2 .}
\end{equation}
This evaluation makes no assertion of constancy on the larger
class that would result from averaging just at \(Y\) when
\(R>0\).

\proofstep{2}{The two depth orders and the scalar reference}\hypertarget{proofstep:4488643}{} 

If \(M=t\), then \(3\delta>g\). Thus \(U_c\) has order
\(2X+\delta>(k-A)/2\). The mixed exponent and cubic are
killed since \(3X+3\delta/2+W>M\). This proves \(K_E/G_E=1\).
The height of \(x_A\) is at most \(b-2j\) by
\(t-\delta-A=b-2j+g-\delta\), so the test quotient in
\eqref{calc:155a} applies, including equality. Moreover
\(H_*=A+g-3\delta<A\), giving the ordinary compact comparison
by \eqref{calc:154b}--\eqref{calc:154f}. This proves the upper assertion.

If \(M=k\), the norm of the centre agrees with \(V\)
modulo orders \(>2X+R\) by \(P_0>R\). The same holds at
\(c=0\) for \(V_0\). The calculation of \eqref{calc:177e} now applies
word for word to the mixed exponent and the cubic, using
\(\delta\ge g/2\). In particular at equality the two leading
terms combine to \(-4c y_0^3/3\). For the reducible reference
use \eqref{calc:165g} and the scalar tests at \(\chi\kappa,\chi\).
If the dominating height \(M\) is even, the two normalized
ground integrals at \(q+\alpha,q\) are still equal. They have
the same middle grade \(M/2>B\), where their quotient of
integrands is \(\psi_F(\alpha x)/\kappa(1+x)=1\).
At odd height both are one. The coefficient \(q+\alpha\)
is ordinary on orders \(>M/2\) in either case. Consequently
the common normalization cancels just as in \eqref{calc:177b}. The
correction of \eqref{calc:139d} kills both unit increments since
\(8X>4B>2a+1\) here, using \(a=4A/3,\ A<B,\ B\ge2\).
We obtain
\begin{equation}\label{calc:177j}
\fitmath{.86\linewidth}{K_E/G_E=Q_\nu(V)/\kappa_D(1+V_0).}
\end{equation}
Finally the compact calculation in \eqref{calc:177a} uses only
\(r=t-j\ge B,\ u=A,\ v_2=I,\ 0\le g\le1/2\le I\)
in this lower order. In detail \(r+\delta+A=j-g\)
rounds to \(j\) for the constant change, and
\(h_*\le b-2j\) by the same integrality.
The required strict margins are
\(2\delta+I-g>0,\ 2\delta+2A-g>0,\ 2r+\delta>t-B\).
In degrees two and three the first variations other than the
linear one are killed by \(r+B+2\delta>j\), and the nonlinear
ones by \(2r+2\delta>j\). Thus the same test quotient and
\(\kappa_D(1+V_0)\) occur. The compact root therefore gives
exactly \eqref{calc:177j}.
\end{proof}

\begin{proposition}[Smaller relative breaks at the third boundary conductor]\label{calcs:D3.35}
Let \(e\ge2\) and \(s=16e-5\). Every strict closest-pair source
with \(i<b'\le4e-3\) satisfies all signed tests induced from
ramified quadratics, including all scalar translates.
\end{proposition}
\begin{proof}
By Lemma~\ref{calcs:D3.32} we may assume \(w=2i+b'\ge4e-1\).
Both \(b'\) and \(w\) are odd.
We use the first quadratic field \(R/F\) and the relative block of
Proposition~\ref{calcs:D2.16}. The relative Swan \(S=s-2i\) exceeds \(3b'\). Thus \eqref{calc:140b}
and its equality discussion exclude a primitive block or an induction
of least break \(S/3\), and \eqref{calc:134b} gives arithmetic inducing break
\(b'\). This applies also after a lower scalar move by \eqref{calc:133a}, Proposition~\ref{calcs:D2.16}.
Write \(D/R\) for this arithmetic quadratic, \(\theta\) for its
line and \(\beta\) for a true ordinary coefficient. Put
\begin{equation*}
\fitmath{.987\linewidth}{D_0=s/4=4e-5/4,\quad I=i/2,\quad C=b'/4,\quad A=I+C=w/4.}
\end{equation*}
In particular \(I\le e,\ C\le e-3/4\), and \(I<e\) implies
\(I\le e-1/2\). For \(w\le8e-5\) use Proposition~\ref{calc:131} with \(K=4e-2\),
compatible with this block by Proposition~\ref{calcs:D2.16}. The only larger possibility is
\(i=2e,\ b'=4e-3,\ w=8e-3\).

\proofstep{1}{The arithmetic coefficient at the largest different}\hypertarget{proofstep:4492378}{} 

At this endpoint use the forward argument of \eqref{calc:160a}. We have
\begin{equation*}
\fitmath{.987\linewidth}{S=12e-5,\qquad n=(s+1)/2=8e-2,\qquad
 D_*=\min(S-2b',2\lfloor S/4\rfloor+2)=4e+1>2i .}
\end{equation*}
Thus \eqref{calc:134b} gives the relative weight in \eqref{calc:134c}, and evaluation
at the conjugate pair gives absolute weight at least
\(4+D_*+2i>4+n\). The power-basis transport therefore allows
the arithmetic coefficient on the compact side.

Take \(K=4e-3,\ G=4e,\ H_0=6e-3\), so \(w=2G-3\).
The first estimate for \(E=e_{2,D/F}\) in \eqref{calc:131c} still
has gain \(G\), by the distance bound \eqref{calc:131b} and \(v_D2=G\).
In the second line of \eqref{calc:131c} and the last line of \eqref{calc:131d} use
\(w\) in place of \(2G\). Indeed on each basis element
the second estimate in \eqref{calc:131c} still has gain \(2G\), since
the replacements using \(a^4/\pi\in U_D^G\) have polar gain
\(w+G\) and pure gain at least \(2G\). Only the mixed
basis terms and the polar in \(E(A_0 y+B_0 a^2 y)\) for the
digit sum \(r_t=A_0+B_0 a^2\) require the weaker bound.
The first line of \eqref{calc:131d} is unchanged by the norm identity
in \eqref{calc:122g}, since \(w\ge G\).

The grades of \eqref{calc:131e}, \eqref{calc:122a} are
\begin{equation}\label{calc:178b}
\fitmath{.86\linewidth}{(I_N,L_N,J_N,L'_N)=
 \begin{cases}
 (6e-2,\,2e+1,\,4e,\,4e-1),&N=s,\\
 (2h-2e+1,\,2h-6e+3,\,2h-4e+2,\,2h-4e+2),&N=4h>s.
 \end{cases}}
\end{equation}
Both cases give \(2L\ge J,\ 4L>N/2,\ 2L+G>N/2\), and
\(\min(4L+w,2L+L'+w,3L+w+G,2L+2L'+G,4L')>N .\)
In particular \(4L'_s=s+1\). The ordinary bounds at \(I_N\)
are strict as well. The stationary argument through \eqref{calc:131f}
therefore applies. On \(J_{4h}=2h-G+2\) the weaker second-minor
estimate suffices, since \(-4h+2J_{4h}+w=1\). Raw duality gives
\begin{equation*}
\fitmath{.987\linewidth}{v_D(d(t)-r_t d_1)\ge-2h-4e+2=-2h-H_0+\alpha_0,
            \qquad \alpha_0=2e-1.}
\end{equation*}
The four norm changes gain at least \(4\alpha_0\) by \eqref{calc:122g},
and the two margins in \eqref{calc:122h} are
\(N-3h-4e+2,\ 2N-6h-8e+5\), both positive for
\(N=\max(s,4h)\). This gives exactly \eqref{calc:122h} with \(d_1\)
of \eqref{calc:131f}.

Projection in \eqref{calc:122i} uses \(G=4e\) and gives
\((s+G)/2-3H_0+w>0\). The norm supplement is trivial in
grade \(8e-4\) by \(s-4H_0+\min(w,8e-4)>0\).
For \eqref{calc:118c} the upper translation uses
\(L_s+4h-s\ge L_{4h}\) for \(h\ge4e-1\).
The odd-increment bound at grade \(v\) is
\(-s+v+2L_s+G=v-8e+7\).
Also \(\Delta_{D/F}=\omega_{D/R}|_{F^\times}\) kills
\(U_F^{2e-1}\) since \(4e-2>b'\).
Thus \eqref{calc:107p}--\eqref{calc:107q} and the forward proof of Proposition~\ref{calc:131} give the
correction \(\mu=M_\beta(\theta)\) with
\begin{equation}\label{calc:178c}
\fitmath{.86\linewidth}{\mu(U_D^{8e-4})=1 .}
\end{equation}
The resulting label \(\theta/\mu\) is ordinary at grade \(n\)
and has the required scalar factors and central character.
As in \eqref{calc:160a}, compact separation identifies it with the label
of Proposition~\ref{calcs:D2.16}. We have used only the forward calculation at this
coefficient.

\proofstep{2}{Reduction to the largest test break}\hypertarget{proofstep:4495578}{} 

Write \(f=K/4\) with the choice of \(K\) just made in each
range. Take a least-break induction from \(H/F\) of break
\(j\), put \(B=j/2,\ t=b/2\) for the odd core Swan
\(b\ge3j\), and make the scalar moves of \eqref{calc:149a}. Write
\(k=\max(D_0,h),\ M=\max(k,t)\). For \(w\le8e-5\),
Proposition~\ref{calcs:D3.6} leaves only \(j=2e,\ M\le4e\).

The same reduction holds at \(w=8e-3\). For \(j<2e\)
apply \eqref{calc:148a} with joint estimation parameter
\(f'=A/2=e-3/8\), retaining \(f=C=e-3/4\) in the
source prescription. We have \(B\le e-1/2<f',\ M>4f'\).
In \eqref{calc:148b}, \(r=B/2<C,\ 2\ell=r,\ \Gamma=e-B/2\).
The three margins of \eqref{calc:148c} are at least \(3/8=f'-f\),
the middle one by \(\Gamma-\Gamma_0=f'-C\). Thus the
centre reaches the original group in \eqref{calc:178b}, as does
\(Y=(M-A-\ell)/2\) since \(Y+\ell\ge (D_0-A-f)/2\).
The last projection retains \(\Gamma_1+r=e=A-f\) and
\(D_0>4f\). For \(j=2e,\ M>4e\) use \eqref{calc:152b}--\eqref{calc:152c}
with \(B=e,\ M-D_0>B-f,\ A\le2B\). In both cases the
test argument and formal identity are those of \eqref{calc:160a}.

We now have \(B=e,\ 3j\le b<4j\). Put
\(d=c+q,\ z_E=\beta+d,\ \lambda=M+v d\), with \(c\)
the test coefficient and \(q\) the remaining scalar
coefficient. Write \(M=4e-\epsilon\). The three depth orders give
\begin{equation}\label{calc:178d}
\fitmath{.86\linewidth}{\begin{aligned}
 \epsilon&=5/4,\quad\lambda\ge1/4 &&\text{if } D_0>t,\ q=0,\\
 \epsilon&=1/2,\quad\lambda=0 &&\text{if } t>D_0,\ q=0,\\
 \epsilon&\in\{1,0\},\quad\lambda=0 &&\text{if } h>\max(D_0,t).
\end{aligned}}
\end{equation}
The quotient argument of \eqref{calc:155a} applies with
\(u=\min(A,B)\) since \(M+u>4e\).

For the unit in \eqref{calc:154b}, write \(z=\beta+q\) and
\(V=\alpha z/(z^2+p_T z+n_T)\), with \(\alpha\)
as in \eqref{calc:149b}. The source correction kills \(U_D^{8e-3}\)
by Proposition~\ref{calc:131} or \eqref{calc:178c}. If $D_0>t$ and $q=0$,
\(V\equiv\alpha/\beta\) modulo grade \(8e-3\), since
\(4vV=8e-5\) and the denominator gains
\(\min(D_0-t+e,2(D_0-t))\ge1/2\). Moreover
\(\mu(1+\alpha/\beta)=1\) by the scalar test of height \(j\)
as in \eqref{calc:172a}. Indeed \(L'_s=(s-w)/2\ge4e-1\);
if equality holds then \(i=2e\), so in every case
\(2L'_s+2i>4j\). The trace is ordinary and all higher
norm terms are killed on this residual grade by \eqref{calc:139c}.
Both arithmetic integrals localize there with identical
residual phases. At \(h=4e-1\), \(V\equiv\alpha/q\)
modulo grade \(8e-3\), since \(4vV=8e-4\) and
\(v(\beta/q)=1/4\). Thus \(\mu(1+V)=1\) by
\(4e-2>b'\) in the relative quadratic. In the other cases
\(4vV\ge8e-3\). The line \(\theta\) is ordinary throughout,
since \(8e-5>6e-2\ge L'_s\). For the scalar use \eqref{calc:139c}
at \(h=4e\), and also at \(h=4e-1\) if \(I>1\).
The only exception is \(i=1,\ h=4e-1\), treated next.

If \(A<e\), then \(A=e-1/4\). The test break is
strictly above the last permutation break \(2A-I\).
Apply \eqref{calc:155c}--\eqref{calc:155f} with \(M+A>4e\). In using Proposition~\ref{calcs:D2.10}
on the source, its trace reaches \((M-A)/2\), hence the
original refinement, and the cubic vanishes there by
\(3(M-A)/2+A>D_0\). Both source supplements at the joint
norm are one by \(M+e>2A+2f,\ M+e>A+3f,\ D_0>4f\),
as in \eqref{calc:157b}. If \(i=1,\ h=4e-1\), retain the scalar
second minor on both sides by \eqref{calc:176b}. Its proof uses
\(s>4w\) only for the source refinement and ordinary
unit already supplied here. Indeed \(g_0=1=2I<A\),
\(P_0=e-A+I/2=1/2\), and \(s>4j\). Thus its correction
is identical on the two sides. This proves the comparison for
\(A<e\) and \eqref{calc:154b} in all remaining cases.

\proofstep{3}{A stronger second-minor bound at the centre}\hypertarget{proofstep:4499201}{} 

Suppose \(A=e+g>e\). Then \(1/4\le g\le I-3/4\)
and \(I\ge3/2\) by parity. We use \(E=D\otimes_F H\),
\(W=A+\ell,\ r,\ \Gamma_1,\ \Gamma_2,\ \Gamma\) of
\eqref{calc:148b}, with \(\Gamma_0=g-e+2\ell\). Write
\begin{equation*}
\fitmath{.987\linewidth}{X=(M-A-e)/2,\quad Y=(M-W)/2,\quad Z=M-W-X,\qquad
 m_0=\min(e-2\ell,\Gamma-\Gamma_0,g).}
\end{equation*}
We use \eqref{calc:158c} for \(x_*=L/z_E\), where \(L\) represents
\eqref{calc:127b}. In particular
\(v x_*\ge X+m_0/2,\ vT_1(x_*)>(M-e)/2\), with
\(T_m=e_{m,E/H}\). Directly from \eqref{calc:148b},
\begin{equation*}
\fitmath{.987\linewidth}{m_0=\begin{cases}
   g&r\ge C,\\
   \min(e-r,e-C,g)&r<C.
 \end{cases}}
\end{equation*}
For \(r\ge C\), \(I<e\) and \(g\le I/2\), with equality
at \(r=C\). For \(r<C\), \(2\ell=r\), and \(g>I/2\)
if \(I<e\), while \(g=C>e/2\) if \(I=e\).
Thus \(m_0\ge3/4\) except possibly at \(g=1/4\), which
forces \(r>C,\ 2\ell=e-g\).

We claim at the centre and for every \(v x\ge Y\) that
\begin{equation}\label{calc:178e}
\fitmath{.86\linewidth}{vT_2(x)\ge 2X+g+3/4=M-2e+3/4.}
\end{equation}
On the latter set use \(2Y+\Gamma=2X+e-\ell+\Gamma\).
For \(r<C\) one has \(e-r+\Gamma=I\), for \(r=C\)
use \(\Gamma=\min(g,2\ell)\), and for \(r>C\)
use \(\Gamma=I/2\) and \(2\ell=e-g\).
At the centre the case \(r>C\) follows from \(m_0=g\)
and \(I/2\ge3/4\).

For \(r\le C\) set \(p'=e-2\ell\). We use \(r_d\in RH\)
from \eqref{calc:127d} when \(I<e\) and \(r_d\in D\) from \eqref{calc:127f}
when \(I=e\). The gain in replacing \(dT_2(y)\) by
\(T_2(r_d y)\) above \(2v y+v d\) is at least \(g\).
Indeed for \(I<e\) it is \(\Gamma+I/2\), equal to \(I\)
when \(r<C\) and at least \(I/2=g\) at equality.
For \(I=e\) use
\(\min(r+\min(C,e-r),2C-r)\ge C=g\).
We may therefore use the full test of \eqref{calc:157f} on
\(v y>(M-A)/2=Z-p'/2\). The first factor of \eqref{calc:127b}
is one, and for \(x=r_d y\) we have \(2v x>-A\).
In \eqref{calc:148h} the source second minor is represented by \(d_1\)
and the source norm has trivial trace. The two quadratic norm
representatives apply since
\(2vT_1(x)>A+2\ell-2e\ge-e\) and
\(2vT_1(y)>M+A+2\ell-2e\ge M-e\).
With the notation of \eqref{calc:157f} this proves
\begin{equation}\label{calc:178f}
\fitmath{.86\linewidth}{v\big(L-r_d(d_1-d_H(1))-d_H(q)\big)\ge X-M+p'/2 .}
\end{equation}
By \eqref{calc:139c}, \(v d_1\ge-A+I/2\) since its character is
trivial on orders \(>-I/2\). Thus after division by
\(z_E\) the two displayed approximating terms have orders
at least \(X+(e-C)/2\) and \(X+g/2\), respectively,
using \(g\ge I/2\). The second term is a convergent sum
of products from \(D,H\), and so is the first when \(I=e\).
Such sums gain \(I\) in the second minor by \eqref{calc:139c} and
the trace gain \(A\) on mutual polars, as before \eqref{calc:148d}.
For \(I<e\) apply \eqref{calc:127d} to \((d_1-d_H(1))/z_E\).
If \(r<C\) the gain is \(I\). If \(r=C\) the gain
\(g\) suffices because \(e-C=g=I/2\ge3/4\).
The polar between the two approximating terms gains
\(W-e+(e-C+g)/2\ge g+3/4\), since \(g\ge I/2\ge3/4\).
The pure error gains \(p'+\Gamma\ge I\), and every polar
with the error gains at least
\(W-e+p'/2=g+e/2\). This proves \eqref{calc:178e}.

\proofstep{4}{Localization at all four depths}\hypertarget{proofstep:4502430}{} 

Bound \eqref{calc:178e} is strictly above \((M-e)/2\), and above
\(M/2\) whenever \(q\ne0\), including \(h=4e-1\).
The ground second coefficient is then ordinary by decomposition
through \(H\) and the first-minor bound. On both sets of
arguments the source trace reaches the original lattice since
\(m_0+2\ell\ge e-f\) and \(Y+\ell\ge(D_0-A-f)/2\).
For clarity use \(X'=X+1/8\) when \(w\le8e-5\), and
\(X'=X+3/8\) at \(w=8e-3\), where \(m_0=3/4\).
Both \(v x_*\) and \(Y\) are at least \(X'\).
Indeed \(Y-X=(e-\ell)/2\). Substitution gives
\begin{equation*}
\fitmath{.987\linewidth}{\begin{gathered}
 2X'>(M-A)/2,\quad 4X'>M/2,\quad
 3X'+W-e>(M-e)/2,\quad X'+W>M/2,\\
 \min(4X'+2W-A,4X'+2W-e,5X'+W,6X'+W-e,8X')>M .
 \end{gathered}}
\end{equation*}
For the first range use \(M\ge A+2e,\ 3M-4(A+e)\ge5/4,\ 3M-3A-5e\ge e\). At the endpoint
\(A=2e-3/4\) and \(X'\ge e/2+1/8\) at \(M=D_0\),
with all margins increasing thereafter.
Finally \(3Y+W>M,\ 4Y+e>M\) since \(2A<M\).
Thus the expansion and the two translations of \eqref{calc:148a}
prove \eqref{calc:126d} with the actual offsets.

\proofstep{5}{Identifying the norm and cubic supplements}\hypertarget{proofstep:4503560}{} 

Put \(R_0=g-e/2\), nonzero by oddness of \(w\).
If \(R_0<0\) the fourth norm has margin at least
\(-2R_0-\epsilon+2m_0>0\), and the cubic needs
\(3m_0>g-2\ell+\epsilon\). For \(r<C\) one has
\(I<e\) and \(2\ell=r>e/2\), so both follow from
\(m_0\ge3/4,\ -2R_0\ge1/2\). For \(r\ge C\)
use \(m_0=g\). The only smaller value \(g=1/4\)
has \(2\ell=e-g\) and \(-2R_0=e-1/2\).
The two scalar supplements are trivial by
\(M+e>2A+2f,\ M+e>A+3f,\ D_0>4f\).

Now let \(R_0>0\). We have \(r<C,\ 2\ell=r\).
Dropping the two quadratic representatives in \eqref{calc:178f} gives
\begin{equation*}
\fitmath{.86\linewidth}{v(x_*-x_a)\ge X+p/2,\qquad x_a=d_1 r_d/z_E,\qquad
 p=\min(g,e-r),\qquad v x_a\ge X+(e-C)/2 .}
\end{equation*}
The needed fourth norm gain above \(4X\) is
\(2R_0+\epsilon-\lambda\le2R_0+1\) by \eqref{calc:178d}.
For \(w\le8e-5\), \(p\ge R_0+1\). Indeed at \(I<e\),
\(p=I/2\) and \(p-R_0=e-C+(e-I)/2\ge1\), and at
\(I=e\) use \(r\le e/2,\ e-g\ge5/4\).
As in \eqref{calc:172a}, the pure error gains \(2p\), the mixed changes
gain at least \(p+\Gamma\ge g\) and \(W-e\ge g\).
The norm approximation gains \(I\) in \eqref{calc:127d}, or at least
\(\min(C,e,2(e-r))=g\) in \eqref{calc:127f}. All suffice since
\(g\ge2R_0+5/4\).

At \(w=8e-3\) the required gain is at most \(e-1/2\).
Here \(g=C=e-3/4\) and \(p\ge e/2\). The pure change
gains \(2p\), the quadratic change gains
\(p+\Gamma+3/4\ge g+3/4\), and the odd changes gain
at least \(W-e+4\cdot3/8\ge g+3/2\) since both
the approximant and the error have order at least \(X+3/8\).
The norm approximation gains at least \(g\) in addition to
the \(4\cdot3/8\) on the pure approximant. This gives the
norm supplement also at this endpoint.

For the cubic the required gain over \(3X\) is
\((g-r+\epsilon)/2\). The three changes have doubled
gains at least \(p+2(e-C),\ 2p+e-C,\ 3p\).
If \(p=e-r\) use \(g-r+\epsilon\le p+1/2\),
\(e-C\ge3/4\) and \(p\ge3/4\).
If \(p=g<e-r\), use \(g>e/2\ge1\) and
\(\epsilon\le5/4\). The square approximation has
precision \(p\) with the additional \(3(e-C)/2\)
from the approximant. Thus the cube has exponent
\(-d_1^3 d\,r_d/(3z_E^2)\). At \(I=e\) the gain
\(e\) on tracing to \(D\) and \(M+e>A+3f\) kill
both cubics by \eqref{calc:125c}. At \(I<e\) the squared trace
comparison gains \(\Gamma_1+r=e\). In both cases
\(e\ge A-f,\ D_0>4f\), so the original projection in
\eqref{calc:152c} suffices. This identifies both factors of \eqref{calc:126d}
with the source supplements. The formal identity and the
test quotient give \eqref{calc:154a}. Together with the unit
calculation and the scalar cancellation above, this proves the
signed comparison.
\end{proof}

\begin{proposition}[Primitive tests at the third boundary conductor]\label{calcs:D3.36}
For \(e\ge2\) and \(s=16e-5\), the full signed comparison
holds for every primitive quadratic test and every scalar
translate, in both source families of Proposition~\ref{calc:146h}.
\end{proposition}
\begin{proof}
It remains to treat the tests of \eqref{calc:176d}. The calculation uses the first quadratic field twice.
The source unit is the product of an element of this field
and an ordinary unit. In the arithmetic integral the only
extra phase is evaluated by two quadratic norms.

We use Proposition~\ref{calcs:D3.5} and \eqref{calc:156a} with a common odd tame Sylow field \(K/F\),
of degree \(d_0\). In this proof \(v\) extends \(v_F\) throughout,
including on \(K\). Thus break numbers in the statements below
are divided by the tame ramification index when necessary.
We use raw additive characters from \(K\). We write \(R=PK\)
for the first quadratic field, \(D/R\) for the inducing quadratic
of the arithmetic block over \(R\), and \(D_N/P\) for the ground compact field. Let \(H/K\) induce the restricted primitive
test by a line \(\xi\) with true raw coefficient \(c=c_A\).
Write \(M=RH,\ E=DH\). Set
\begin{equation}\label{calc:179a}
\fitmath{.86\linewidth}{\begin{gathered}
 B=(6e-1)/6,\quad t=3B,\quad I=i/2,\quad C=l_A/4,\quad
 A=I+C,\quad k=\max(s/4,h),\quad \delta=k-t,\quad g=4B-k,\\
 k=4e-5/4\quad(q=0),\qquad k=4e-1\quad(q\ne0,\ i=1).
 \end{gathered}}
\end{equation}
Here \(i,l_A\) are the first and relative arithmetic breaks,
\(h\) and \(q\) the height and ordinary coefficient of a
dominating scalar if present. Lower scalars have been moved to
the source. The test field has break \(2B\), its line has
Swan \(4B\), and \(v c=-t\). Denote by \(r,\ell\) the trace
gains from \(M\) to \(R\), and from \(E\) to \(D\). By \eqref{calc:148b}
\begin{equation*}
\fitmath{.987\linewidth}{\begin{aligned}
 r&=B-I/2\ (B>I),\qquad r=B/2\ (B<I),\\
 2\ell&=r+(r-C)_+,\qquad W=A+\ell,\\
 \Gamma_1&=I+r-B,\qquad \Gamma_2=2(C+\ell-r).
 \end{aligned}}
\end{equation*}
These are distinct-break towers. Indeed \(B\ne I\).
For \(i=1\), and also for \(i=3,\ e\ge3\), the relative
Swan \(s-2i>12e\) gives a quadratic induction with
\(l_A=l_N\) by \eqref{calc:129a}, \eqref{calc:134b}. Here \(l_N\) is the compact
relative break and \(4r\) is nonintegral. The only smaller
relative Swans are at \(e=2,\ i=3,4\). By the least-break
bound or the primitive restriction in Proposition~\ref{calcs:D3.5}, respectively,
\(l_A\le7,19/3\) in these two cases. An induced break is
integral, and a primitive block gives equality with the
indicated upper bound, distinct from \(4r=13/3,11/3\).
In particular all fields in the tower are totally ramified
over \(K\).

Here are useful bounds for the proof. Put
\begin{equation*}
\fitmath{.987\linewidth}{m=\min(C,r),\quad u=\max(C,r)-\delta,\quad
 V=(k-W)/2,\quad X=(k-A)/2-\ell=V-\ell/2 .}
\end{equation*}
Then
\begin{equation}\label{calc:179b}
\fitmath{.86\linewidth}{\begin{gathered}
 5/4\le C\le e,\quad 3C+I\le k,\quad A\ge e-1/4,\quad
  m>2u,\quad \delta>\ell/2,\\
 X>\ell,\quad 2X>B,\quad
 2X+\Gamma_1=2B-u,\qquad 2X+\Gamma_2>2B .                    
 \end{gathered}}
\end{equation}
For the bounds on \(C,A\), use \(2i+l_N\ge4e-1\) when
\(l_A=l_N\). In the two smaller relative Swans use \(l_A>i\)
as in \eqref{calc:156a}, oddness of nonmaximal induced breaks, and the
bounds just obtained. The upper bound on \(3C+I\) is the
relative least-break bound. For \(e\ge3\), \(u\le3/4\)
and \(r\ge e-11/12\). If \(C\le3/2\) then \(C<\delta\)
and \(r-\delta\le1/3\), also giving \(m>2u\).
For \(e=2,\ i=1\), \(r=19/12>3/2\) and the same argument
works when \(C\le3/2\), using \(C-\delta\le1/4\).
For \(e=2,\ i=3,4\), \(u\le1/2,1/3\), respectively, while
\(r=13/12,11/12\). These prove \(m>2u\).
Also \(2\ell\ge m,\ \ell\le r\le B,\ 2\delta>B\).
The identity for \(\Gamma_1\) now gives \(2X>B\) since
\(u+\Gamma_1<B\) by \(\Gamma_1=I/2\) for \(B>I\)
and \(\Gamma_1=13/12\) for \(i=4\).
If \(r>C\), then \(B>I\) and \(2X-2\ell=A-g>0\).
Otherwise \(2\ell=r\le B\). Finally the last margin is
\(\delta+C-\max(I,B)>0\).

\proofstep{1}{Two quadratic norm phases}\hypertarget{proofstep:4510520}{} 

Let \(\nu\) be the translated arithmetic inducing line on \(D\),
with true raw coefficient \(z_A\), of order \(-k\).
When \(q\ne0\) take this coefficient by \eqref{calc:130b} first from
\(K\) to \(R\) and then from \(R\) to \(D\), as in \eqref{calc:151c}.
The line is ordinary on \(v y>(k-A)/2\).
For \(T=D,M\) use the notation \(N_T=N_{T/R}\) in this
calculation. Choose \(Z\in R\) of order \(-I\) to normalize
the raw character on \(R\), and use \(d_D,d_M\) from \eqref{calc:130b},
so that with \(b_D=C,\ b_M=r\)
\begin{equation*}
\fitmath{.987\linewidth}{\psi_T(Zd_T y)=\psi_R(ZN_T y)\quad(v y>-b_T/2),\qquad
 v d_T=-b_T,\qquad a_T=-Z N_T d_T .}
\end{equation*}
Thus \(a_T\) is a raw ordinary coefficient for \(\omega_{T/R}\)
on \(v y>b_T\). Write \(A_A=N_D z_A,\ n_A=N_{H/K}c\).
Take the norm representative \(L\) given by \eqref{calc:130b} for \(E/D\)
at \(z_A\), so \(\psi_E(Ly)=\psi_D(z_A N_{E/D} y)\) on
\(v y>V\), and put \(x=L/z_A\), of order \(X\). We claim
\begin{equation}\label{calc:179c}
\fitmath{.86\linewidth}{{\displaystyle
   \psi_M(c N_{E/M}x)
      =\psi_R\big((a_D+a_M)n_A/A_A\big).}}
\end{equation}
The two sides have order at most two. Indeed the left exponent
has order \(2X-t=-I-r-u\), and the right summands have orders
\(-I+2(\delta-b_T)\), while \(2u<m\le e\).
This proves the identity for \(u<0\). In what follows signs
in these phases may be changed.

Let \(a_{E/D}\) be the raw coefficient obtained by the same
norm construction for \(\omega_{E/D}\). We first have
\begin{equation}\label{calc:179d}
\fitmath{.86\linewidth}{\begin{aligned}
 v\big(a_{E/D}-Z(d_M^2+d_D d_M)\big)&>-A-2\ell+u,\\
 v\big(N_{E/M}x-a_{E/D}/z_A\big)&>2X+u .
 \end{aligned}}
\end{equation}
For the first line restrict \(\omega_{M/R}\) by norm from \(D\).
On \(v y>\max(\ell,r/2)\) both the trace and norm reach
order \(>r\), so the phase is
\(\psi_R(a_M(\Tr_{D/R}y+N_D y))\).
Its coefficient there is \(a_M+Z d_D s_0\), where \(s_0\in D\)
approximates a square root of \(a_M/Z\) as in \eqref{calc:130b}.
In detail both its square and norm agree with \(a_M/Z\)
to relative order \(C\), which suffices since
\(v y>r-C/2\). The norm identity applies to \(s_0 y\)
by the same inequality. Comparing squares, \(s_0\) agrees
with \(d_M\) to relative order \(m/2\), since \(v2=e\ge m\).
Also \(d_M^2\) agrees with \(a_M/Z\) to relative order \(r\).
The raw duality error in the coefficient on \(D\) has order
\(\ge-A-\max(\ell,r/2)\), and
\(2\ell-\max(\ell,r/2)\ge m/2>u\).
This proves the first line. For the second, \eqref{calc:130b} gives
\(L^2\) equal to \(a_{E/D}z_A\) to relative order \(\ell\).
The change of \(x^2\) to its norm over \(M\) gains
\(C+\ell-r\). Both gains are at least \(m/2\).

Choose \(v_0,v_1\in M\) by \eqref{calc:130b} with squares and norms
agreeing to relative order \(r\) with \(1/A_A,N_D d_D/A_A\),
respectively. They approximate \(1/z_A,d_D/z_A\) to relative
order \(m/2\) by the same square comparison. Hence by \eqref{calc:179d}
the left side of \eqref{calc:179c} is
\begin{equation*}
\fitmath{.987\linewidth}{\psi_M\big(Zd_M c(d_Mv_0+v_1)\big)
       =\psi_R\big(Z n_A N_M(d_Mv_0+v_1)\big).}
\end{equation*}
Indeed \(v(c(d_Mv_0+v_1))\ge-u>-r/2\).
In this norm the cross term gains \(r>2u\) by the trace
ideal, and the two approximating norms have that precision
as well. This gives \eqref{calc:179c}.

\proofstep{2}{The arithmetic quotient}\hypertarget{proofstep:4513913}{} 

We use \(K_E\) for the residual Tate factor as in \eqref{calc:108a}.
We have
\begin{equation}\label{calc:179e}
\fitmath{.86\linewidth}{\frac{K_E(\nu_E\xi_E,z_A+c)}{K_E(\nu_E,z_A)}
            =\psi_R\big((a_D+a_M)n_A/A_A\big),}
\end{equation}
with subscripts on characters indicating norm pullback.
Indeed \(\nu_E\) is ordinary at \(z_A+L\) on \(v y>V\).
For \(T_j=e_{j,E/H}\), on \(v y\ge X\) we have
\begin{equation*}
\fitmath{.987\linewidth}{v T_1(y)\ge X+W-B>B,\qquad
 v T_2(y)\ge2X+\min(\Gamma_1,\Gamma_2)>B .}
\end{equation*}
The first strict inequality uses \(A>g\). The cubic and
quartic are killed in the ordinary exponent since
\(3X+W=k+X-\ell>t\), \(4X>2B\). The product of the trace
and second minor is killed as well, since both have orders
\(>B\). Thus \(\psi_E(cy)/\xi_E(1+y)=\psi_H(-c T_2(y))\)
on this lattice. On \(v y>V\) the last phase is one since
\(2V+\Gamma_1=2B-u+\ell>2B\) and \(2V+\Gamma_2>2B\).
This gives the two ordinary laws with the same
displacement \(L\). Tate localization therefore restricts the
integrals to \(x+\{v y\ge V\}\). The two centres agree there
since \(v(L/(z_A+c)-x)=X+\delta>V\). On this coset the
polar variation of the second minor is killed since
\(X+V+W>t\), using \(\delta>\ell/2\).
In the decomposition of \(T_2(x)\) through \(M\) the norm
of the trace is killed by \(\Gamma_2\). The remaining term
is \(\Tr_{M/H}N_{E/M}x\), proving \eqref{calc:179e}
by \eqref{calc:179c}.

We use compact symbols \(z_N=\beta_N+q,\ \Gamma=\Lambda\chi_{D_N}\)
over the ground field. For \(j=A,N\) put
\begin{equation*}
\fitmath{.987\linewidth}{\begin{gathered}
 P_j=\Tr_{D_j/R}z_j,\quad A_j=N_{D_j/R}z_j,\quad
 G_j=N_{D_j/K}z_j,\quad
 Z_j(T)=N_{D_j/K}(1+T/z_j),\\
 U_j=1+p_j/z_j+n_j/z_j^2 .
 \end{gathered}}
\end{equation*}
Here \(D_A=D\), and for the subscript \(N\) traces and norms
are the genuine ground ones embedded over \(K\). The test
traces and norms \(p_j,n_j\) satisfy \eqref{calc:104b}, so that
\begin{equation}\label{calc:179f}
\fitmath{.86\linewidth}{v p_j\ge-2B,\quad v p_N\ge1-2e,\quad v n_j=-6B,\quad
                  v(n_N/n_A-1)>3B/2 .}
\end{equation}
The second bound uses ground integrality.
Write \(\Omega\) for the primitive test determinant.
The comparison of \eqref{calc:103d} with \eqref{calc:103e}, at the two respective
anchors, now concerns
\begin{equation}\label{calc:179g}
\fitmath{.86\linewidth}{\frac{\psi_K(4p_N)}
 {\Gamma(U_N)^{d_0}\Omega_K(G_N)\lambda_N(Z_N(c_N))^{d_0}},
 \qquad
 \frac{\psi_K(4p_A)\psi_R((a_D+a_M)n_A/A_A)}
 {\nu(U_A)\Omega_K(G_A)\xi(Z_A(c))}.}
\end{equation}
Here \(\lambda_N,c_N\) are the genuine compact test data.
For the arithmetic expression use exactly \eqref{calc:103e} with
\eqref{calc:179e} retained. Its quadratic reference on \(D\) is
trivial on the residual lattice, since
\((k-A)/2=X+\ell>2\ell\), the normalized break of
\(\omega_{E/D}\). Also \(\Omega_K(G_A)=\Omega_K(G_N)\).
Indeed \(\Omega\) has ground break at most \(2e-1\) by
\eqref{calc:140a} and integrality. Its pullback to \(D\) is killed on
\(v y\ge(k-A)/2\). The trace has order at least
\((k+A)/2>2B\), the second minor at least \(k-A+I=k-C>2B\)
by \eqref{calc:139c}, and the third and fourth are killed by the
same estimates. On the compact side \(1+p_N/z_N\) is
ordinary at \(z_N\), and its norm increment is killed by
\(\Omega\), since \(k+1-2e\ge2e-1/4\) and this exceeds
the required ordinary threshold \(k/2\). Consequently the
matched scalar quotient for \(\Omega\) gives the central
identity just as after \eqref{calc:151k}. Here and below use tame
induction as in Proposition~\ref{calcs:D1.52} for the odd power of each relative root.

\proofstep{3}{Evaluating the source unit over the first field}\hypertarget{proofstep:4517595}{} 

Put
\begin{equation*}
\fitmath{.987\linewidth}{\zeta=\min((k-I)/2,k-I-2C),\qquad
             \zeta'=\min(\zeta,3B/2).}
\end{equation*}
In our normalization \eqref{calc:151c} gives
\begin{equation}\label{calc:179h}
\fitmath{.86\linewidth}{\begin{gathered}
 v A_j=-2k,\quad v P_j\ge-k+C,\quad
 v(P_N-P_A-a_D)\ge-(k+I)/2,\\
 v(P_N-P_A)\ge-k+\zeta,\qquad v(A_N/A_A-1)\ge\zeta .
 \end{gathered}}
\end{equation}
For clarity \eqref{calc:151c} used an additional shift of the compact
coefficient by the first norm representative \(\Delta\)
when \(q\ne0\). Removing it changes the trace by \(2\Delta\)
and the norm relatively by order at least \(k/2-I+C\)
or \(k-2I\). Here \(v\Delta\ge-k/2-I,\ I=1/2\);
each bound suffices for \eqref{calc:179h}.
We will use
\begin{equation}\label{calc:179i}
\fitmath{.86\linewidth}{\zeta'\!>2u,\qquad
 \zeta'+I+C>2e+1/4,\qquad \zeta'+I>e+1/4,\qquad
                    2\delta+\zeta'>(k-I)/2 .}
\end{equation}
For \(\zeta\) use \(\zeta\ge C\ge5/4\),
\(\zeta+I+C=\min((k+I)/2+C,k-C)\), and
\(\zeta+I=\min((k+I)/2,k-2C)\). For \(3B/2\) use
\(I+C\ge e-1/4\) and \(I\ge1/2\). These estimates give
all four bounds by \eqref{calc:179b} and \(e\ge2\).

The following exact factorization avoids using the enhanced
ordinary law prematurely:
\begin{equation*}
\fitmath{.987\linewidth}{u_j=1-n_j/A_j,\qquad
 U_j=u_j\left(1+\frac{p_j+n_jP_j/A_j}{z_j u_j}\right).}
\end{equation*}
The second factor is ordinary at the corresponding coefficient.
For its two terms the orders are at least \(k-2B\)
and \(2\delta+C\), both \(>(k-A)/2\). On the ground
compact side use \(k+1-2e\) for the first bound, putting
both terms above \(k/2\), also sufficient for the scalar
pullback. The first factor belongs to \(R\). Its ground
compact value raised to \(d_0\) is \(\omega(u_N)\), where
\(\omega\) is the determinant of the translated arithmetic
block over \(R\). Indeed the corrections in Proposition~\ref{calc:130}, \eqref{calc:136a}
kill quartic grades at least \(2i\), and \(8\delta\ge2i\).
The unramified sign is trivial on units. For the arithmetic
line the corresponding value is
\(\omega(u_A)\omega_{D/R}(u_A)\), with
\(\omega_{D/R}(u_A)=\psi_R(-a_D n_A/A_A)\), since
\(2\delta>C\). Also \(\omega(u_N)=\omega(u_A)\).
In fact the ratio of the arguments has relative order
at least \(2\delta+\zeta'\). The determinant is ordinary
there at \(P_A+a_D\), of order \(\ge-k+C\), by the true
arithmetic line and \eqref{calc:179i}. Its traced exponent vanishes
since \(k-2\delta\le2e+1/4<\zeta'+I+C\).

The ordinary exponents in the second factors are
\(2(p_j+n_jP_j/A_j)/u_j\)
in the raw \(R\)-character. Dropping the denominator costs
order greater than \(-I\), by \(e-2B+2\delta+I>0\)
and \(e-k+4\delta+C+I>0\). The difference of the two
terms containing \(n_j\) has order
\(\ge e-k+2\delta+\zeta'>-I\) by \eqref{calc:179h}--\eqref{calc:179i}.
We conclude that
\begin{equation}\label{calc:179j}
\fitmath{.86\linewidth}{\frac{\Gamma(U_N)^{d_0}}{\nu(U_A)}
      =\psi_K(4(p_N-p_A))\,\psi_R(a_D n_A/A_A).}
\end{equation}
\proofstep{4}{The two test arguments}\hypertarget{proofstep:4520678}{} 

One may use \(Z_N\) in place of \(Z_A\) in \(\xi\).
Indeed set
\begin{equation*}
\fitmath{.987\linewidth}{Y_j=cP_j/A_j+c^2/A_j,\qquad
 \lambda=\min(\delta+C,2\delta).}
\end{equation*}
Then \(Z_j(c)=N_{M/H}(1+Y_j)\),
\(vY_j\ge\lambda,\ v(Y_N-Y_A)\ge\delta+\zeta\).
The quotient of these norms is ordinary at \(c\), since
\(\delta+\zeta>B\). In its exponent only the trace of
\(Y_N-Y_A\) need be kept. The denominator and pure norm
errors have orders before multiplication by \(c\) at least
\(\delta+\zeta+\lambda,\ 2(\delta+\zeta)\), both \(>2B\)
by \(C,\zeta\ge5/4\). The remaining exponent on \(R\) is
\begin{equation*}
\fitmath{.987\linewidth}{(p_A^2-2n_A)(P_N/A_N-P_A/A_A)
      +(p_A^3-3p_An_A)(1/A_N-1/A_A).}
\end{equation*}
The three required margins are
\(k+\zeta+I-4B,\ k+\zeta+I+e-6B,\ 2k+\zeta+I-8B\).
They are positive by \eqref{calc:179i} and \(g\le7/12\).
This proves the replacement.

Finally we show
\begin{equation}\label{calc:179k}
\fitmath{.86\linewidth}{\frac{\lambda_N(Z_N(c_N))^{d_0}}{\xi(Z_N(c))}
                       =\psi_R(-a_M n_A/A_A).}
\end{equation}
Write \(Z_N(T)=1+\sum_{j=1}^4 D_j T^j\). By \eqref{calc:139c},
\(v D_j\ge jk+(A,I,A,0)_j\), since \(l_N\ge l_A\).
We use \(Z_N(c_j)=\ell_j-n_j z'_j/c_j\) as in \eqref{calc:103g},
where \(j=A,N\) and \(c_A=c\). Reduction of the fourth
degree polynomial gives
\begin{equation*}
\fitmath{.987\linewidth}{\begin{aligned}
 \ell_j={}&1+p_jD_1+(p_j^2-n_j)D_2+
        (p_j^3-2p_jn_j)D_3+(p_j^4-3p_j^2n_j+n_j^2)D_4,\\
 z'_j={}&D_1+p_j D_2+(p_j^2-n_j)D_3+(p_j^3-2p_jn_j)D_4 .
 \end{aligned}}
\end{equation*}
In particular \(\ell_j-1\equiv-n_j D_2\) modulo orders
\(>2B\). For the first term use \(A>g\), for the others
use \(2(k-2B)+I>2B,\ 3\delta+A>2B,\ 4\delta>2B\).
Thus \(v(\ell_N-\ell_A)>2B\) by \eqref{calc:179f}.
The orders of the four terms in \(n_j z'_j\) are at least
\begin{equation*}
\fitmath{.987\linewidth}{k+A-6B,\quad I-2g,\quad A-3g,\quad 2B-4g .}
\end{equation*}
The first is at least \(-e-1/2\) and its difference
has order \(>3B/2-e-1/2>0\). The last three are at least
\(-2/3\). Consequently \(x_N=-n_N z'_N/\ell_N\) has
height at most \(e+1/2<2B\), and
\(v(n_N z'_N-n_A z'_A)\ge-2/3\).

We apply the scalar comparison \eqref{calc:104c} at the ground \(x_N\)
with \(\kappa(\ell_N)\) retained, where \(\kappa=\omega_{H/K}\),
as in \eqref{calc:105l}. Both other factors are one. For the first,
the increment is ordinary at \(c\) and one can drop
\(Z_N(c)\) in its exponent, since \(v(Z_N(c)-1)>B\)
by the bounds on \(D_j\), while \(c(\ell_N-\ell_A)\)
and the difference of \(n_j z'_j\) have orders \(>-B\).
The resulting trace vanishes by \(v p_A\ge-2B\) and
\(e>2/3\). For the scalar factor the ratio of the two
quadratics has increment of order at least
\(\min(3B/2,4B-e-1/2)>e+1/2\), above the scalar height.
It remains to evaluate \(\kappa(\ell_N)\).
Since
\(D_2=\Tr_{R/K}(1/A_N)+N_{R/K}(P_N/A_N),\)
the second term after multiplication by \(n_N\) has order
\(\ge2\delta+2C>2B\). The first gives precisely
\(\kappa(N_{R/K}(1-n_N/A_N))\), since \(4\delta>2B\).
This is \(\psi_R(-a_M n_N/A_N)\) because \(2\delta>r\).
Replacing \(n_N/A_N\) by \(n_A/A_A\) costs relative order
\(\ge\zeta'>2u\), proving \eqref{calc:179k}.

Combining \eqref{calc:179j}, \eqref{calc:179k} gives exactly \eqref{calc:179g}, since the
phases in \eqref{calc:179c} square to one. The same two-power
normalization and odd-degree descent as in Proposition~\ref{calcs:D1.52} recover
the signed ground identity. Together with Lemma~\ref{calcs:D3.32}
and \eqref{calc:176d}, this proves the primitive-test comparison.
\end{proof}

\subsection{Induced tests and the derivative identity}

\noindent\textit{Common support for the two depth orders.}
We give the support argument of \eqref{calc:155d} in the range
needed below, including a change of midpoint. Assume the field
and trace gains of \eqref{calc:155c}, and second-minor gains
\(I,I/2\) over \(D/F,E/H\), respectively. Use
\(D_0=s/4>A,\ B=j/2,\ t=b/2\ge3B,\ C=t-B\), with
\(b\) odd, \(0<I<A<3B/2\), and \(P_0=B-A+I/2>0\).
Here \(C\) denotes the test quantity only. Let
\(z=\beta+q,\ k=-v z,\ M=\max(k,t)\), with \(k\ne t\).
The scalar is absent or has height \(k=M>\max(D_0,t)\).
Write \(\nu=\theta\chi_D\), and take the inputs ordinary
on the open true midpoints. Put
\[
 \begin{gathered}
 W=B+A/2,\quad L_D=B-A/2,\quad
 P=M-2B,\quad X=P/2,\quad Y=(M-A)/2,\\
 R=P+A,\quad d=4B-M-A,\quad
 m=\min(P,Y),\quad g=\min(R,\max(2B,t-2B)).
 \end{gathered}
\]
Thus \(Y-X=L_D>0,\ X+Y=M-W,\ 2P+d=M-A\).
Orders extend \(v_F\), so the closed condition \(v y\ge g/2\)
on \(H\) starts at intrinsic grade \(\lceil g\rceil\).

For a character \(\phi\) over \(K\) at coefficient \(a\) put
\(Q_\phi(u)=\psi_K(au)/\phi(1+u)\).
Choose the offsets on the largest required ideals first.
On \(D\) take \(v u\ge\min(m,(D_0-A)/2)\).
Here \(Q_\theta\) is quadratic with polar
\(\psi_D(\beta uu')\). Indeed \(M\ge3B>2A\) gives
\[
 3P+A-M=2(M-3B)+A>0,\qquad 3Y+A-M=Y>0,
\]
and \(4P-M=3(M-3B)+B>0,\ 4Y-M=M-2A>0\).
Hence \(3m+A>M,\ 4m>M\). Thus the product increment
\(uu'/(1+u+u')\) is ordinary, with the denominator
invisible in its phase. If the scalar presentation uses
\eqref{calc:122c} on a larger ideal, restrict its offset here,
where the cubic is trivial. In the other direction the
restriction of the chosen offset gives the prescribed
refinement there.

For \(q\ne0\) take the ground quadratic refinement on
\(v u\ge\min(m+A,M/2)\), valid since \(3(m+A)>M\).
For \(x\in D,\ v x\ge m\), the trace has order \(\ge m+A\).
The second coefficient has order \(\ge2m+I>M/2\);
the third, the fourth and the product of the first two
have orders at least \(3m+A,4m,3m+A+I\), all \(>M\).
The trace-square identity therefore gives
\[
 Q_{\chi_D}(x)=Q_\chi(\Tr_{D/F}x)\,
     \psi_F(-q e_{2,D/F}(x)),\qquad
 Q_\nu(x)=\psi_D(zx^2/2-(u_D+u_q)x).
\]
Use \(u_q=0\) for the absent scalar. This calculation
retains a scalar trace even when it precedes its ordinary grade.

On \(H\) one has \(g\le C,\ 2g>C\), since
\(2R-C=P-B+2A+M-t>0\) and \(t\ge3B\).
On \(v u\ge g/2\) the same product calculation, keeping
\(1-u-u'\) in the reciprocal, gives
\[
 Q_\xi(u)=Q_H^\circ(u)\psi_H(-cu^3/3),\qquad
 Q_H^\circ(u)=\psi_H(cu^2/2-u_H u).
\]
Indeed \(v(uu')\ge g>C/2\) and the discarded terms have
order at least \(2g>C\). Dividing out the indicated
quadratic and cubic phases leaves an additive character,
giving \(u_H\) by trace duality. The pure refinement
is one for \(v u>C/2\), and agrees with \(Q_\xi\) on
\(v u\ge C/2\). All three choices satisfy \eqref{calc:32}.

Now set \(S=\Tr_{E/D}y,\ U=N_{E/D}y,\ T_i=e_{i,E/H}(y)\).
On \(v y\ge X\) we have
\[
 vS\ge Y,\quad vU\ge P,\quad vT_1\ge R/2,\quad
 vT_2\ge P+I/2,\quad vT_3\ge3X+A/2,\quad vT_4\ge 2P.
\]
For \(\Phi=(\nu\circ N_{E/D})(\xi\circ N_{E/H})\)
put \(\mathcal A(y)=\psi_E((z+c)y)/\Phi(1+y)\) and let
\(\Psi\) be the formal Gaussian integrand at \(z+c\)
with offset \(u_D+u_q+u_H\). The trace-square identities and
the actual norm increments give
\[
 \begin{aligned}
 \Psi(y)&=Q_\nu(S)\psi_D(-zU)\,
                 Q_H^\circ(T_1)\psi_H(-cT_2),\\
 \frac{\mathcal A(y)}{\Psi(y)}
  &= Q_\nu(U)\psi_D(zSU)\,
      \psi_E(-cy^3/3)\psi_H(-cT_4).
 \end{aligned}
\]
In fact \(S,U\) belong to the same quadratic domain. In dividing
the test norm by \(1+T_1\) the remaining increment is ordinary,
since \(P+I/2>C/2\) by \(C\le P+B\) and \(P\ge B\).
Retain \(T_2+T_3-T_1T_2+T_4\).
The other fourth-degree terms gain at least \(A\) over
\(4X=2P\ge C\), and higher terms have order \(>C\).
Newton's identity combines \(T_1^3/3-T_1T_2+T_3\)
into \(\Tr_{E/H}(y^3)/3\). The term at \(T_4\)
can remain precisely when \(M=t=3B\).

Both integrands are one on \(v y>Y\).
Indeed \(vS>Y+L_D\) and \(2Y+2L_D+I=M+2P_0\)
kill the source refinement there, including its scalar part.
Use \(vU>2Y=M-A\), \(3Y+A>M,\ 4Y>M\)
in the source norm and product. On the test side
\(vT_1>M/2,\ vT_2>2Y+I/2=M-B+P_0\)
and \(3Y+W>M\).
Since \(M-W=X+Y>Y\), this proves the actual conductor,
including the last nontrivial grade. Multiplication by
\(1+y'\) in the Tate integral and addition of \(y'\)
in the Gaussian, for \(v y'>Y\), have the common multiplier
\(\psi_E((z+c)yy')\). The annihilator starts at grade
\(8(M-W)-\lfloor8Y\rfloor=\lceil8X\rceil\).
Thus the entire closed residual ideal above is valid
for both normalized phases, in either order of the depths.

The same \(u_H\) works for the unshifted test reference by
localization at \(v y\ge C/2\), including its closed digit.
For a shift \(x\) with \(-v x\le 2C-g\) and \(-v x<t\),
the dual test grades are
\(\lceil g\rceil,\ 2C+1-\lceil g\rceil\).
On the latter the norm term is killed and the trace
is ordinary for the scalar. Indeed already on the first
ideal \(v\Tr_{H/F}y\ge g/2+B>(-v x)/2\).
Here \(g+B\ge C\), with equality only for \(t>4B\),
when \(2C-g=t\) and the strict height bound applies.
For \(d\ge0\) we have \(g=R\) and must keep the scalar
refinement at the norm as in \eqref{calc:180e}. For \(d<0\)
we have \(g=\max(2B,t-2B)\); now \(3g/2>C\)
since \(t\ne4B\). Thus the cubic is killed and the norm
is ordinary for the scalar since \(g>(2C-g)/2\).
This also gives the support for the formal shift with
the original test offset.

\begin{proposition}[The lower comparison below the midpoint]\label{calcs:D3.37}
We use the source presentation of \eqref{calc:155a}, or that of
Proposition~\ref{calc:131a} with \(w>K\), and write \(\mu=\theta/\Lambda\).
Let a least-break ramified quadratic test have break \(j\),
core Swan \(b\), and coordinates \(\alpha,p,n\) as in
\eqref{calc:149b}. If
\[
 q=0,\qquad 3j/2\le b/2<s/4,\qquad s/4+w/4\le2j,
\]
then, for \(V=\alpha\beta/(\beta^2+p\beta+n)\), the ratio of
the compact to the arithmetic signed factor is \(\mu(1+V)=1\).
No further restriction involving the source second-minor gain
is required.
\end{proposition}
\begin{proof}
Let \(D,\theta,\Lambda,\beta\) be as in \eqref{calc:155a}, with the true
arithmetic coefficient, or use a presentation of Proposition~\ref{calc:131a} with
\(w>K\). Put \(\mu=\theta/\Lambda\). We use a ramified quadratic
inducing field \(H\) of least break \(j\), the test coordinates
of \eqref{calc:149b}, and the lower reference of \eqref{calc:154a}. Assume
\begin{equation}\label{calc:180a}
\fitmath{.86\linewidth}{\begin{gathered}
 B=j/2,\quad A=w/4,\quad M=s/4,\quad q=0,\quad
 3B\le t=b/2<M,\quad d=4B-M-A\ge0,\\
 \delta=M-t,\qquad Q=\beta^2+p\beta+n,\qquad
 V=\alpha\beta/Q,\qquad V_0=\alpha/\beta .
 \end{gathered}}
\end{equation}
Write \(i\) for the least increment of the source. We retain
both the cubic of the test and the scalar refinement at the
compact endpoint.

\proofstep{1}{Arithmetic residual integral}\hypertarget{proofstep:4526026}{} 

All orders below extend the ground valuation. We have
\(A+d<B\le e\), so the last permutation break is less than
\(j\) by \eqref{calc:155a}, even in the second source range. Thus \eqref{calc:155c}
holds on \(E=DH\). Put
\begin{equation*}
\fitmath{.987\linewidth}{X=M/2-B,\quad P=2X=M-j,\quad Y=(M-A)/2=P+d/2,\quad
 W=B+A/2,\quad L_D=B-A/2,\quad R=j-d,\quad C=t-B .}
\end{equation*}
In particular \(X>B/2,\ P>B,\ L_D>d,\ 2P+d=M-A\),
\(3X+W=M-d/2\). Write \(Q_\phi(u)=\psi_K(a u)/\phi(1+u)\)
for an input \((K,\phi,a)\).

On \(v u\ge P\), \(Q_\theta\) has the exact quadratic
refinement with polar \(\psi_D(\beta uu')\), since
\(3P>M-A,\ 2P>(M-A)/2\). This is the argument of \eqref{calc:107b}
with the true ordinary law. If this domain begins earlier
than \eqref{calc:112a}, choose its offset first and restrict. For \eqref{calc:131e}
use \eqref{calc:122c} on the larger of the two domains, with the cubic
killed at \(P\). Both source supplements at \(Q\) are one
in this case. Indeed put \(f=K/4,\ g=A-f>0\). In the notation
of \eqref{calc:157b} one has \(v d_1\ge-(A+f)/2\) by \eqref{calc:131f}, and
\(v(S^2)\ge\min(M+B,M+g)\) by \eqref{calc:125c} and the trace of the
geometric expansion over \(H\). Thus \(v(d_1^3S)>-A\)
by \(M>4f\). The norm exponent has order at least
\(M+3\delta-2(A+f)>-B\), since \(A<B\) and \(M>3B\).

On \(H\), use order \(\ge R/2=X+A/2\) (intrinsic grade
\(\lceil R\rceil\)). As \(2R>C\), the same product
calculation through degree three gives
\(Q_\xi(u)=\psi_H(cu^2/2-u_H u-cu^3/3).\)
Indeed \(uu'/(1+u+u')\) is ordinary and replacing its
denominator inverse by \(1-u-u'\) costs order \(2R>C\).
After removing the cubic the polar is the quadratic one.
The pure quadratic refinement is one at orders \(>C/2\).
The resulting offsets satisfy \eqref{calc:32}.

The ordinary cutoff \(v y>Y\) and residual cutoff \(v y\ge X\)
follow by \eqref{calc:155d}, since \(X+Y+W=M\). On the residual ideal
write \(S=\Tr_{E/D}y,\ U=N_{E/D}y\) and
\(T_i=e_{i,E/H}(y)\). Then \(vS\ge Y,\ vU\ge P\),
\(vT_1\ge R/2,\ vT_2\ge P>C/2\). In dividing the test norm
by \(1+T_1\), keep \(T_2,T_3,-T_1T_2\), since \(4X>C\).
Newton's identity combines the three cubic terms, including
the test refinement at \(T_1\). For the source use the polar
of \(Q_\theta\) on \(S+U\) and
\(\Tr_{E/D}(y^2)=S^2-2U\). The term at \(S\) cancels with
the formal integrand, leaving \(Q_\theta(U)\psi_D(\beta SU)\).
Thus the ratio of actual integrand to formal Gaussian is
\begin{equation}\label{calc:180c}
\fitmath{.86\linewidth}{\Omega_c(y)=Q_\theta(U)\,\psi_D(\beta S U)\,
                                  \psi_E(-cy^3/3).}
\end{equation}
This ratio is constant modulo orders \(>X+d/2\). Indeed
\(S\) then varies by order \(>P+d\) and \(U\) by order
\(>P+d\) by the relative trace gain \(L_D>d/2\) on its
polar. We use \(2P+d=M-A,\ 3X+W=M-d/2\).

Average over translations of order \(\ge P\), inside that
precision since \(X>d/2\). Here \(2P+W>M\); the formal
test phase is one by \(P+A/2>C/2,\ 2P>C\) and the source
trace is ordinary by \(P+L_D>M/2\). The formal Gaussian
on this ideal is therefore \(\psi_D(-\beta N_{E/D}y)\).
Let \(L\) represent its inverse by \(\psi_E(Ly)\), as
in the norm calculation of \eqref{calc:159c}. Then
\(vL=-M/2-B,\qquad N_{E/D}L=-\alpha\beta(1+O(B-A+i/4)).\)
Indeed \(M>j,\ A<B\), and \eqref{calc:130b}--\eqref{calc:130c}
give the norm with a raw coefficient of \(\kappa_D\) to
relative order \(L_D\). The ground coefficient \(\alpha\)
works above \(B-i/4\) by \eqref{calc:139c}. Thus it differs
from that raw coefficient by order at least
\(-A-B+i/4\), a relative gain \(B-A+i/4\). The precision
\(B-A+i/4\) exceeds \(d\). Raw duality now selects
\(y_c=L/(\beta+c)\) modulo orders \(>X+d/2\).
Hence \(K_E/G_E=\Omega_c(y_c)\), with the same averaging
on the integrand. In particular \(U_c=N_{E/D}y_c\)
agrees with \(V\) modulo orders \(>P+d\), and similarly
\(U_0\) agrees with \(V_0\) at \(y_0=L/\beta\).

There is a direct evaluation of the two remaining exponents.
Their product is
\begin{equation*}
\fitmath{.987\linewidth}{\psi_E(\beta y_c U_c-cy_c^3/3)
   =\psi_E((\beta+c)y_c^3)
   =\psi_E(Ly_c^2)
   =\psi_D(\beta U_c^2).}
\end{equation*}
In the first equality use \(U_c/y_c^2=1+O(L_D)\)
and \(1+1/3=4/3\), since the starting raw margin is
\(-d/2\). The last equality uses \(v(y_c^2)=P\).
One can replace \(U_c\) by \(V\) both here and in the
refinement since \(2P+d=M-A\). Thus
\begin{equation}\label{calc:180d}
\fitmath{.86\linewidth}{\frac{K_E}{G_E}=Q_\theta(V)\,\psi_F(\alpha^2 J),\qquad
 J=\Tr_{D/F}
       \left(\frac{\beta^3}{(\beta^2+n)^2}\right).}
\end{equation}
Here \(p\beta\) in \(Q\) costs relative order \(\ge B+\delta\)
and is invisible in the last exponent, whose raw margin is
at least \(-d\). The actual \(V\) is retained in \(Q_\theta(V)\).
The formal identity \eqref{calc:108f}--\eqref{calc:109i} gives \eqref{calc:154a} with
\(R_{x_A}\) replaced by the formal Gaussian quotient of
\eqref{calc:120b}, written \(R^G(x_A)\). We compare both sides to
that same formal expression.

\proofstep{2}{Actual test quotient and scalar refinement}\hypertarget{proofstep:4530769}{} 

Put \(r=t-j\ge B,\ h=t-A-\delta=2C-R\). By \eqref{calc:154c} with
gains \(A,i/2\) we have, for \(x=x_N\) or \(x_A\),
\begin{equation*}
\fitmath{.987\linewidth}{v x\ge-h,\qquad v\Delta x\ge-j+2\delta+i/2,\qquad
 v\Delta\ell\ge R,\qquad \Delta x=x_N-x_A .}
\end{equation*}
These bounds use only the polynomial reductions there.
Write \(D_x=n+p x+x^2\). In \eqref{calc:105l} take \(x=x_N\) and
a scalar \(\eta\) ordinary at \(x\). Its argument is \(1+u\)
where \(u=-\alpha x/(D_x+\alpha x)\). We claim the exact
identity
\begin{equation}\label{calc:180e}
\fitmath{.86\linewidth}{R_x\, Q_\eta(u)=R^G(x),\qquad
           Q_\eta(z)=\psi_F(x z)/\eta(1+z).}
\end{equation}
Here \(R_x\) is \eqref{calc:105f} for this choice of scalar. The proof
accounts for the possible failure of three ordinary bounds
simultaneously.

Take intrinsic test grades \(I_*= \lceil R\rceil\) and
\(J_*=2C+1-I_*\), so that \(J_*>h\ge C\). On grade
\(J_*\) the product is ordinary at \(c+x\), by the
norm and trace bounds of \eqref{calc:155a}, and both formal phases are
one. This localizes each integral to \(v y\ge R/2\).
Write \(T=\Tr_{H/F}y,\ N=N_{H/F}y\).
On this ideal \(vT\ge R/2+B>h/2,\ vN\ge R\).
The scalar refinement \(Q_\eta\) is quadratic at order \(R\)
since \(3R>h\) and \(2R>h/2\), by \(2R>C\). Thus the
formal shift is \(\psi_F(-xN)\), whereas the actual shifted
integrand divided by the formal one is
\(\psi_H(-cy^3/3)\,Q_\eta(N)\,\psi_F(xTN).\)
The denominator integrals agree by localization at the
ordinary midpoint without the shift.

Average over translations \(v y'>C/2\). On this ideal the
formal integrand restricts to \(\psi_F(-xN_{H/F}y')\);
write its inverse as \(\psi_H(d_x y')\), by \eqref{calc:130b}.
When \(-v x<j\) use \(d_x=0\) since \(C\ge j\). Raw
duality selects
\begin{equation*}
\fitmath{.987\linewidth}{\gamma=d_x/(c+x)\pmod{v\ge C/2},\qquad
 v\gamma\ge R/2,\qquad
 N_{H/F}\gamma=w_x+O(C),\qquad w_x=-\alpha x/D_x .}
\end{equation*}
For \(-v x\ge j\) the norm estimate has error of order
at least \(R+B>C\) by \eqref{calc:130b}--\eqref{calc:130c}, and for smaller
height \(v w_x>C\). All three extra phases are constant
on the selected coset and on every coset of this size.
Indeed the norm changes by order at least \(C\), since
\(R/2+C/2+B\ge C\), and \(C+R>h,\ 2C>h\).
For the trace change use \(R+C/2+B>h\), and for the
cubic use \(R+C/2>C\).

Both \(u\) and \(N_{H/F}\gamma\) agree with \(w_x\)
through errors of order at least \(C\) since \(2R>C\).
Thus their two refinements give
\(Q_\eta(w_x)^2=\psi_F(-xw_x^2)\), by the polar law
and \(v(2w_x)>h/2\). The remaining two phases are
\begin{equation*}
\fitmath{.987\linewidth}{\begin{aligned}
 \psi_H(-c\gamma^3/3)&=\psi_F(\alpha^2x^3 n/D_x^3),\\
 \psi_F(x\Tr\gamma\,N\gamma)
                     &=\psi_F(\alpha^2x^5/D_x^3).
 \end{aligned}}
\end{equation*}
For the first, replace \(d_x^2\) by \(-\alpha x\) through
relative precision \(B\), and pair \(d_x\) with
\(\alpha xc/(3(c+x)^3)\). For the second pair \(d_x\)
with \(xN\gamma/(c+x)\). The two arguments have orders
at least \(R\) and \(R+A+\delta\), respectively, both
greater than \((h-B)/2\). Apply \eqref{calc:130b} again. All substitutions,
including dropping \(1/9\), are legitimate: the raw margins
for the cubic and the last two ground phases are at least
\((2R-C)-R/2,\ 2R-h,\ 2R-h\), respectively, each greater
than \(-B\). When \(-v x<j\) both displayed ground
exponents are killed directly by \(t\ge3B\).
The three ground phases now cancel since \(px/n\) has
order \(>B\). This proves \eqref{calc:180e}.

Finally \(R^G(x_N)/R^G(x_A)\) is the value of
\(\psi_F(-\Delta x N)\) at the same centre, since
\(v\Delta x>-j\ge-C\). It follows that
\begin{equation}\label{calc:180f}
\fitmath{.86\linewidth}{\frac{R^G(x_N)}{R^G(x_A)}
       =\psi_F(\alpha\,\Delta x\,x_A/(n+x_A^2)).}
\end{equation}
Indeed \(-v\Delta x-R\le d-2\delta-i/2<B\), so the
\(px\) term can be removed. Replacing \(x_N\) by \(x_A\)
costs positive order by
\(v(\alpha(\Delta x)^2/n)\ge 2t-3j+4\delta+i>0\).

\proofstep{3}{A derivative identity for the reduced polynomial}\hypertarget{proofstep:4534876}{} 

In the compact comparison retain \(\kappa(\ell_N/\ell_A)\).
The \(\xi\)-increment in \eqref{calc:105l} is ordinary, since
\(R>C/2,\ r+2\delta+i/2>C/2\). The nonlinear terms of
\eqref{calc:149f} are killed by \(2r+\delta>C\). Thus use \eqref{calc:149g}
and its cancellation with the additive part of the source
increment and \(L_N/L_A\), exactly as in \eqref{calc:154a}. The
source quotient left over is \(Q_\theta(V)\mu(1+V)\).
For the inverse scalar in \eqref{calc:105l} use \eqref{calc:180e}. Its linear
exponent, together with the remaining term of the inverse
test character, is
\begin{equation*}
\fitmath{.987\linewidth}{\frac{\alpha x_N^2}{D_{x_N}+\alpha x_N}
                  -\frac{\alpha x_A^2}{D_{x_A}}
     \ \equiv\ -\frac{\alpha^2 x_A^3}{(n+x_A^2)^2}
                     \quad\text{in }\psi_F .}
\end{equation*}
Indeed \(v(\Delta x/c)\ge r+2\delta+i/2>B\), so both
the square change and \(p\Delta x/n\) have relative scale
\(>j\) in units of \(n\). The first denominator change
\(\alpha x_N/D_{x_N}\) has order at least \(R>B\);
its square is killed, and the surviving term has margin
\(2R-h>-B\), permitting the other substitutions.

Write \(A_m=e_{m,D/F}(1/\beta)\), and set
\begin{equation*}
\fitmath{.987\linewidth}{L_0=1+A_2 n+A_4 n^2,\qquad T_0=A_1+A_3 n,\qquad
       D_0=L_0^2+nT_0^2,\qquad x'=nT_0/L_0 .}
\end{equation*}
These are the even and odd parts of \(Z\), and their
combination at \(X^2=n\) in characteristic two.
By reduction at fixed norm in \eqref{calc:149c}, in the remaining
phases one can use
\begin{equation*}
\fitmath{.987\linewidth}{\ell_A\sim L_0,\qquad x_A\sim x',\qquad
  \Delta\ell\sim\alpha A_1,\qquad
  \Delta x\sim\alpha(nA_2+A_1 x')/L_0 .}
\end{equation*}
Here and in these reductions signs can be changed on the
remaining ground exponents, whose orders exceed \(-B\).
For precision, use the scaled basis of \eqref{calc:149e} with
\(P_i=\lambda p_i,\ N_0=\lambda^2 n\).
The constant coefficients for degrees one through four are
\(P_i,\ P_i^2-N_0,\ P_i^3-2P_iN_0,\ P_i^4-3P_i^2N_0+N_0^2\); the inverse coefficients are
\(-N_0\) times the preceding constants starting with \(1\).
The scaled gains of degrees one through four are
\(\delta+A,2\delta+i/2,3\delta+A,4\delta\).
Dropping \(P_A\) and even terms gives errors \(>B\)
in \(\ell_A\) and \(>B\) in \(x_A/c\).
For \(\Delta\ell\) the error has order \(>j\), since
all other derivatives gain \(B\) before the coefficient
and every nonlinear term gains \(2r\).
For \(\lambda\Delta(\ell x)\) only the degree-two
derivative survives through \(j\), giving
\(-\lambda\alpha n A_2\). Division by \(\ell_N\) gives
the indicated \(\Delta x\) formula with error of order
\(>j\) in units of \(c\), up to the common sign.
In making the replacements in \eqref{calc:180f}, the error \(>B\)
in \(x_A/c\) suffices since \(v(\Delta x/c)>B\).
In the cubic the same substitution is made first on the
terms with gain \(A+\delta\); the error needs checking
also when that gain is near \(B\). In fact if \(x_A/c\)
is replaced by \(x'/c\) in the cubic the cost in ground
order is at least \(-2j+t+2(A+\delta)+B>0\), since
\(t\ge3B\).
The quadratic character is linear at order \(R>B\), so
its exponent is \(\alpha^2 A_1/L_0\).

Combining this character, \eqref{calc:180f} and the residual cubic,
the compact factor relative to the same formal expression
is \(Q_\theta(V)\mu(1+V)\psi_F(\alpha^2 J_N)\), where
\begin{equation}\label{calc:180g}
\fitmath{.86\linewidth}{\begin{aligned}
 J_N&=\frac{A_1}{L_0}
     +\frac{(nA_2+A_1 x')x'}{L_0(n+(x')^2)}
     +\frac{(x')^3}{(n+(x')^2)^2}\\
    &=\frac{L_0A_1+nA_2T_0}{D_0}
                    +\frac{nL_0 T_0^3}{D_0^2}
                         \qquad\text{in characteristic two}.   
 \end{aligned}}
\end{equation}
To evaluate \(J\) in \eqref{calc:180d}, let \(a_m\) now denote
the four conjugates of \(1/\beta\). In characteristic two
one has the rational identities
\begin{equation}\label{calc:180h}
\fitmath{.86\linewidth}{\sum_m\frac{a_m}{1+n a_m^2}=\frac{L_0T_0}{D_0},\qquad
 J=\frac{d}{dn}\left(n\frac{L_0T_0}{D_0}\right)
     =\frac{L_0 A_1+n A_2 T_0}{D_0}
                         +\frac{nL_0T_0^3}{D_0^2}.}
\end{equation}
For the first identity introduce \(z^2=n\) and take the
logarithmic derivative in \(z\) of
\(\prod_m(1+za_m)=L_0+zT_0\). If this derivative is \(U\),
the desired sum is \(U+zU^2\).
For the second differentiate with the \(a_m\) fixed;
each summand is \(a_m/(1+n a_m^2)^2\).

For passage back to mixed characteristic one must keep
the odd-coefficient gain \(A\). After clearing the unit
denominators the resulting identities in \eqref{calc:180g}--\eqref{calc:180h} are
symmetric polynomial identities modulo two in the \(a_m\),
with coefficients in \(\mathbf Z[n]\). Their differences
are twice integral polynomials in \(A_1,A_2,A_3,A_4,n\),
by the integral theorem of symmetric polynomials. Each
monomial has weight one for weights \(m\) on \(A_m\) and
\(-2\) on \(n\), with nonnegative powers of \(n\). It
therefore contains an odd coefficient and has order at
least \(M+A\), by \eqref{calc:139c}. After multiplication by
\(2\alpha^2\) the order is at least \(e-d>0\).
Thus the equality holds in the additive character, and the
ratio of the compact to the arithmetic signed factor is \(\mu(1+V)\).

\proofstep{4}{The quartic character on the two odd lines}\hypertarget{proofstep:4540172}{} 

For clarity, the true arithmetic coefficient gives a
stronger statement on odd lines than the kernel estimate
for all units. If \(u=t'/\beta\) or \(u=t'\beta\), with
\(t'\in F,\ v u\ge P\), then
\(\mu(1+u)=1 .\)
Indeed apply the formal Fourier quotients of \eqref{calc:118c}.
In Proposition~\ref{calc:131} these hold with the grades of \eqref{calc:131e}. In \eqref{calc:112a}
use \(l=(s+1)/2-w,\ m=(s+1)/2\) there. For the latter
upper quotient, at height \(h'>M\) use grades
\(2h'+1-w,2h'\); the translating vector
\(\beta y/t\) in the proof of \eqref{calc:118c}, \(v t=-h'\),
has grade at least \(l+4h'-s\ge2h'+1-w\).
Both scalar polar identities thus hold with the same
proof. In each quotient use the \emph{quadratic} refinement,
one at orders \(>Y\) by the true ordinary law. Both
perturbations are one at orders \(\ge Y\), since their
exponents there have order at least
\(P-M+2Y=P-A>0\). Translation by orders \(>Y\) in
each sum selects precisely orders \(\ge Y\): the
polar coefficient remains \(\pm\beta\) times a principal
unit. Indeed the extra product of traces is killed since
the lower bound \(L\) for the residual domain in ground
orders has \(L+A\ge M/2\) for either source prescription;
its cost against \(v y'>Y\) is positive. Thus the formal
quotients are one. For Proposition~\ref{calcs:D2.10} the cubic character is
trivial above grade \(G=w-K\), and the norm phase in
\eqref{calc:122h} has order at least \(M+P-2(A+f)>0\), including
at zero shift. This proves the assertion on the odd lines.

Finally, both kernels kill orders \(>2A\), by \eqref{calc:155b}
or Proposition~\ref{calcs:D2.10}. In \(V\) the term \(p\beta\) in the denominator
can be dropped at this precision since \(P+B>2A\).
Expand the remaining unit increment as
\(\alpha\sum_{m\ge0}(-n)^m\beta^{-1-2m}\).
Modulo orders \(\ge P+A\) every summand is a sum of
the two odd lines, each of order at least \(P\).
Indeed in the valuation basis \(1,\beta,\beta^2,\beta^3\)
reduce powers by the characteristic polynomial. Both
directions of the recurrence preserve the order bound
since the norm has exact order \(-4M\); every term that
changes parity gains \(A\) by the first and third
coefficient bounds \eqref{calc:139c}. The same polynomial, divided
by \(\beta\), replaces \(\beta^3\) by a combination of
\(\beta,\beta^{-1}\) to that precision. Since \(P>A\),
the discarded error and the product of the odd increments
have orders \(>2A\). Multiplicativity on these two units
therefore gives \(\mu(1+V)=1\).
\end{proof}

\begin{proposition}[All induced tests for equal increments above \(12e\)]\label{calcs:D3.38}
At every odd \(s>12e\), a source in the equal-increment
alternative of \eqref{calc:140a} satisfies all induced quadratic
tests and every scalar translate, in both depth orders. This
includes the different-four family and requires no additional
condition on \(s+w\). Primitive tests are treated by the
subsequent tame comparison.
\end{proposition}
\begin{proof}
Use Proposition~\ref{calc:146h} for scalar and unramified
tests. For a least-break ramified induction use Proposition~\ref{calcs:D3.6}
when \(M>2j\). For \(M\le2j,\ M+A>2j\) and \(w>1\),
use the inner computations \eqref{calc:157a} and \eqref{calc:159a}.
For \(w=1\) in this last range use \eqref{calc:155a} directly.
Indeed \(s>4w,\ k>3j/2,\ k-H_*\ge2k-2j>2e>w-a\),
and a dominant scalar has integral height \(k=M\), hence
\(k=2j\) by \(A=1/4\). Thus its scalar proviso holds too.
This reduction uses none of the boundary conclusions at
\(16e-1,16e-3,16e-5\). It leaves only a
least-break ramified induction with
\begin{equation*}
\fitmath{.987\linewidth}{3B\le t=b/2<4B,\quad j=2B,\quad
 k=\max(s/4,h)>3e,\qquad M=\max(k,t),\qquad
              d=4B-M-A\ge0.}
\end{equation*}
Here \(h\) is the scalar height, \(A=w/4,\ I=a/2=2A/3\).
As usual \(z=\beta+q\) with \(q=0\) or \(k=h>t,s/4\),
\(\nu=\theta\chi_D,\ \Gamma=\Lambda\chi_D\), and
\(\delta=|k-t|>0\). In particular \(A+d<B\le e\).
For \(w>1\) use the refinement and prescription in \eqref{calc:157a}
with \(K=\lceil w/2\rceil\). The supplements there are both
one since \(M>3B,\ B>I\). For \(w=1\) use \eqref{calc:112a}.
We keep \(X,P,Y,W,L_D,R,C\) of \eqref{calc:180a}, with
\begin{equation*}
\fitmath{.987\linewidth}{X=M/2-B,\quad P=2X,\quad Y=P+d/2,\quad R=j-d=P+A,\quad C=t-B.}
\end{equation*}
Put \(Q=z^2+pz+n,\ V=\alpha z/Q\), so \(vV=P+M-k\).
We have \(\Gamma(1+V)=\nu(1+V)\) by \eqref{calc:139d}, since
\(4P>4B>\max(2a+1,2)\) when \(w\ge3\), and by the kernel \(U_D^2\) in \eqref{calc:112a}
when \(w=1\), since \(4P>4B\ge2\).
For \(w\ge3\) use \(B>A\ge3/4\).

\proofstep{1}{Source character with the dominating scalar}\hypertarget{proofstep:4544854}{} 

On orders \(\ge P\) the exact refinement
\(Q_\nu(u)=\psi_D(zu)/\nu(1+u)\) is quadratic with offset
\(u_D+u_q\). For the untwisted part use \eqref{calc:180c} and its
proof with \(s/4\le M\). For the scalar note that
\(\Tr u\) has order at least \(P+A\).
It can precede the ordinary scalar group. Take the quadratic
refinement of the scalar on this whole trace ideal, valid by
\(3P>M,\ 2P>M/2\). Its restriction to the ordinary group
is one, so the offset satisfies \eqref{calc:32}. In dividing the norm
by \(1+\Tr u\) the only remaining term is the
ordinary second coefficient, since the cross term and all
higher terms have order \(>M\). The trace-square identity
gives precisely the claimed offset. These offsets may be
chosen first on the larger domain and then restricted.
If \eqref{calc:131e} starts earlier, keep its cubic there, which already
vanishes at order \(P\).

The ordinary ideal \(v y>Y\) localizes both joint expressions
to \(v y\ge X\), exactly as in \eqref{calc:155d}. On that domain the
test trace has order at least \(R/2\); keep its cubic as
in \eqref{calc:180c}, with \(2R>C,\ P>C/2,\ 4X>C\).
For \(S=\Tr_{E/D}y,\ U=N_{E/D}y\) the resulting
quotient of integrands is
\(Q_\nu(U)\,\psi_D(zSU)\,\psi_E(-cy^3/3).\)
To localize it put
\begin{equation*}
\fitmath{.987\linewidth}{D_1=\begin{cases}
         d&q=0,\\
         \max(d,(A+d-I)/2)&q\ne0 .
       \end{cases}
  \qquad P_0=B-A+I/2 .}
\end{equation*}
Then \(D_1<P_0<L_D\) by \(A+d<B,\ I=2A/3\).
The function \(Q_\nu\) is one on orders \(>P+D_1\).
Indeed \(P+D_1\ge Y\), and when \(q\ne0\) the scalar second
coefficient has order \(>2P+2D_1+I\ge M\).
A change of order \(>X+D_1/2\) in \(y\) changes \(S,U\)
by orders \(>Y+D_1/2,\ >P+D_1\), respectively.
As \(2P+D_1+A\ge M,\ 3X+W+D_1/2\ge M\), the quotient
is constant on these classes.

Average by orders \(\ge Y-D_1/2\) as in \eqref{calc:177i}. The
inequalities needed for this average are exactly
\begin{equation*}
\fitmath{.987\linewidth}{L_D>D_1,\quad B>D_1,\quad P_0>D_1,\quad
                    2(B-A)+I>D_1.}
\end{equation*}
They give, in order, additivity and constancy under translation,
ordinariness of the test trace, vanishing of its second
coefficient in the exponent, and vanishing of the scalar
second coefficient on the source trace. In detail the source
trace has order at least \(M/2+B-A-D_1/2\), above
\((s/4-A)/2\), with ground trace above \(M/2\).
The average therefore uses the representative \(L\) of
\(\psi_D(zN_{E/D}y')\) from \eqref{calc:159c}, with \(vL=-k/2-B\)
and \(N_{E/D}L=-\alpha z(1+O(P_0))\).
To see this independently of any scalar comparison, normalize
the raw additive character on \(D\) as in \eqref{calc:159c}.
The coefficient has intrinsic height \(4k-w\), and
\(E/D\) has break \(4j-w\). Thus \eqref{calc:130b} applies on
\(v y'>(k-W)/2\), containing the averaging ideal by
\(L_D>D_1\). It gives the asserted order of \(L\) and,
by \eqref{calc:130c}, the norm formula to relative order
\(L_D\) with a raw coefficient of \(\kappa\circ N_D\).
On \(v x>B-I/2\) this character is linearized by
\(\alpha\), since the trace is ordinary and the next three
increments exceed \(2B\) by the gains \(I,A,0\).
Duality gives agreement of the coefficients to relative
order \(2B-A-(B-I/2)=P_0\).

At \(y_c=L/(z+c)\) we have \(v y_c=X+(M-k)/2\);
\(U_c\) agrees with \(V\) modulo orders \(>P+D_1\).
We use \(v y_c^2\ge P>(k-W)/2\) in the second norm
evaluation of \eqref{calc:180d}. In either depth order this gives
\begin{equation}\label{calc:181b}
\fitmath{.86\linewidth}{\begin{aligned}
 \psi_E(z y_c U_c-cy_c^3/3)
     &=\psi_E(Ly_c^2)=\psi_D(z U_c^2),\\
 K_E/G_E&=Q_\nu(V)\,\psi_F(\alpha^2 J),\qquad
        J=\Tr_{D/F}\!\left(\frac{z^3}{(z^2+n)^2}\right).
 \end{aligned}}
\end{equation}
The first replacement gains \(L_D>d/2\) and \(v_F(4)>d/2\).
Removing \(pz\) from the last denominator gains
\(B+\delta>d\). No approximation of \(V\) in \(Q_\nu\)
is made here. As in \eqref{calc:180a}, the reference is the formal
expression with the Gaussian quotient of \eqref{calc:120b}. In the
upper order it includes the common fourth power of the
test root, since its normalized integral is the formal
Gaussian at the unshifted midpoint.

\proofstep{2}{One derivative identity for the two reductions}\hypertarget{proofstep:4548527}{} 

Write \(r=t-j\ge B\). For the two scalar arguments at the
test take the common height bound \(h_0=2C-R\).
This is \(t-A-\delta\) below and \(t-A\) above.
In both cases \(h_0<t\); \eqref{calc:154c} gives
\begin{equation*}
\fitmath{.987\linewidth}{v x_i\ge-h_0,\qquad v(\Delta x/c)\ge r+2\delta+I,\qquad
                                v\Delta\ell\ge R.}
\end{equation*}
The proof of \eqref{calc:180e}--\eqref{calc:180f} applies unchanged. Its key
bounds hold also in the upper order by
\begin{equation*}
\fitmath{.987\linewidth}{h_0\ge C,\qquad R+B-C=A+M-t>0,\qquad
                 2R-C=B+A+M-t-d>0 .}
\end{equation*}
In particular \(3R/2-C=A+M-t-d/2>-B\) and
\(2R-h_0=2A+2(M-t)-d>-B\). Thus the quotient
cancels the scalar refinement at the compact argument.
The ordinary test differential in \eqref{calc:149g} applies by
\(R>C/2,\ r+2\delta+I>C/2,\ 2r+\delta>C\).
After cancellation of \eqref{calc:149h} the source contributes exactly
\(Q_\nu(V)\). The remaining three ground exponents are the
linearization of \(\kappa(\ell_N/\ell_A)\), the quotient
in \eqref{calc:180f}, and the cubic left by the two scalar denominators
as in \eqref{calc:180g}. Below the polynomial proof of \eqref{calc:180g}--\eqref{calc:180h}
applies with \(z\) in place of \(\beta\), including a
dominating scalar. Only the coefficient bounds \eqref{calc:139c} on
\(1/z\) were used there.

For the upper order set \(A_i=e_{i,D/F}(z)\). In characteristic
two write, as functions of \(n\),
\(L_0=1+A_2/n+A_4/n^2,\qquad T_0=A_1+A_3/n,\qquad x'=T_0/L_0 .\)
We use a dot for \(d/dn\). The reduction of \(Z(c)\) in
\(1,1/c\) has coefficients \(L_0,T_0\) at \(p=0\) modulo
two. The derivatives in \(p\) of the two coefficients there
are \(\dot T_0,n\dot L_0\), respectively. Indeed the exact
constant and inverse coefficients of \(c^{-2},c^{-3},c^{-4}\)
are
\begin{equation*}
\fitmath{.987\linewidth}{(-1/n,p/n),\qquad(-p/n^2,(p^2-n)/n^2),\qquad
                 ((n-p^2)/n^3,(p^3-2pn)/n^3).}
\end{equation*}
Consequently for the remaining phases we may use
\begin{equation*}
\fitmath{.987\linewidth}{\ell_A\sim L_0,\qquad x_A\sim x',\qquad
 \Delta\ell\sim\alpha\dot T_0,\qquad
 \Delta x\sim\alpha(n\dot L_0+x'\dot T_0)/L_0.}
\end{equation*}
Indeed in the scaled basis of \eqref{calc:149e} the four coefficient
gains are \(\delta+A,2\delta+I,3\delta+A,4\delta\).
Dropping the scaled trace and even terms costs \(>B\)
in the undifferentiated coefficients, and \(>j\) in the
differences since \(r+B\ge j,\ 2r\ge j\). These are the
precisions of \eqref{calc:180g}, including for the last cubic, whose
change has order at least \(t-4B+2(A+\delta)+B>0\).

The three ground exponents after factoring out \(\alpha^2\)
therefore sum in characteristic two to
\begin{equation}\label{calc:181c}
\fitmath{.86\linewidth}{\begin{aligned}
 J_N&=\frac{\dot T_0}{L_0}
    +\frac{(n\dot L_0+x'\dot T_0)x'}{L_0(n+(x')^2)}
    +\frac{(x')^3}{(n+(x')^2)^2}\\
 &=\frac{n\dot x'}{n+(x')^2}+\frac{(x')^3}{(n+(x')^2)^2}
   =\frac{d}{dn}\left(\frac{n x'}{n+(x')^2}\right).
 \end{aligned}}
\end{equation}
For the conjugates \(z_i\) of \(z\), the logarithmic derivative
of \(\prod_i(1+z_i/c)\) at \(c^2=n\) gives
\(\sum_i z_i/(z_i^2+n)=x'/(n+(x')^2)\). Equivalently,
take the coefficient of \(c\) in
\(\sum_i z_i/(c+z_i)=T_0/(c L_0+T_0)\) in the quadratic
algebra. Differentiate after multiplying by \(n\). This is
exactly \(J\) in \eqref{calc:181b}.

For the lift clear unit denominators, using \(1/n\) as variable.
The resulting difference is twice an integral polynomial
in \(A_i,1/n\), of weight \(-1\) for weights \(i,-2\).
Every monomial contains an odd coefficient and a positive
power of \(1/n\); its order is at least \(k+2\delta+A\).
After multiplication by \(2\alpha^2\) the order is at least
\(e-d+\delta>0\). Hence the equality of the two phases holds
over \(F\), which completes the comparison in this depth order.
\end{proof}

\begin{lemma}[A common derivative identity for the joint integral]\label{calcs:D3.39}
Under the hypotheses of Proposition~\ref{calcs:D3.38} or Proposition~\ref{calcs:D4.7}
with \(B>I\) and \(d\ge0\), the residual joint integral is
\eqref{calc:181b} and the test correction is
\eqref{calc:180f}, including the boundary \(M=3B\).
In both depth orders the remaining phases agree by lifting
the following identity in characteristic two
\[
 \partial_n\!\left(\frac{nx'}{n+x'^2}\right)
 =\sum_i\frac{z_i^3}{(z_i^2+n)^2}.
\]
The corresponding calculation of \eqref{calc:182d} is valid when
\(P>2C_{\rm rel}\). In the remaining range \(M\le4B\) of
Proposition~\ref{calcs:D4.7} with \(B>I\), and of \eqref{calc:182d}
with \(P>2C_{\rm rel}\), the same signed comparison holds
when \(d<0\).
\end{lemma}
\begin{proof}
We use the hypotheses in Proposition~\ref{calcs:D3.38} or in Proposition~\ref{calcs:D4.7} for \(B>I,\ d\ge0\), including \(M=3B\). This check starts with the stated trace and minor bounds, the source prescription, the signed compact endpoint and the formal Gaussian identities. It also applies to the corresponding calculation in \eqref{calc:182d} if \(P>2C_{\rm rel}\), where \(C_{\rm rel}=A-I\) there. In the following \(C=t-B\) denotes the test quantity only. Put \(P=M-2B,\ X=P/2,\ Y=(M-A)/2,\ R=P+A,\ W=B+A/2\). Thus
\begin{equation*}
\fitmath{.987\linewidth}{2P+d=M-A,\qquad X+Y+W=M,\qquad
 3X+W=M-d/2,\qquad B\le P,\quad A+d\le B .}
\end{equation*}
At equality \(M=3B\) the source has smaller depth \(k<M\), with no scalar displacement.

\proofstep{1}{Localization with the quadratic refinements}\hypertarget{proofstep:4553894}{}

Use the common support calculation preceding
Proposition~\ref{calcs:D3.37}, with its \(I\) the ground
second-minor gain. It gives the actual quotient
\eqref{calc:180c} with \(\theta,\beta\) replaced by \(\nu,z\)
and the extra factor \eqref{calc:193c} at \(M=t=3B\).
For \(d<0\), \(3X+W=M-d/2>M\) and \(Y+P+A>M\)
remove the two cubic phases.

Set \(D_1=\max(0,d)\) for \(q=0\) and
\(D_1=\max(0,d,(A+d-I)/2)\) otherwise.
Here \(D_1<P_0=B-A+I/2<L_D\).
Indeed \(d\le B-A\), \(A>I\), and the scalar bound
\((A+d-I)/2<P_0\) is equivalent to \(P>2(A-I)\),
automatic for equal increments since \(P\ge B>I\).
An increment in \(y\) of order \(>X+D_1/2\) changes
\(S,U\) by orders \(>Y+D_1/2,\ >P+D_1\);
the cross term in \(U\) gains \(L_D\).
The refinement at the norm change is one by
\(P+D_1\ge Y\) and, for the scalar,
\(2P+2D_1+I\ge M\). Its polar is trivial by
\(2P+D_1+A\ge M\). The two cubic phases are unchanged
by \(3X+W+D_1/2\ge M\); the fourth term is constant
modulo \(v>X\). Hence we can average additively on
\(v y'\ge Y-D_1/2\), inside this precision since \(Y-X=L_D>D_1\).

On that ideal \(vT_1\ge(M-D_1)/2>C/2\) since \(B>D_1\),
and \(vT_2\ge M-B+P_0-D_1>C\). The source trace exceeds
\(Y\), with scalar second-minor margin at least \(2P_0-D_1>0\).
The formal restriction is exactly \(\psi_D(-zN_{E/D}y')\).
Its inverse representative \(L\) from \eqref{calc:159c}
applies since \(2Y-D_1>k-W\). The annihilator of this
closed averaging ideal selects
\[
 y=\frac{L}{z+c}\pmod{v>X+D_1/2},\qquad
 v\left(\frac{L}{z+c}\right)=X+(M-k)/2.
\]
At \(M=t=3B\) the strict inequality \(k<M\) kills
\eqref{calc:193c} on the whole class, even when \(D_1=0\).
For \(d\ge0\) the second norm evaluation in \eqref{calc:181b}
is valid since \(2P+W-k\ge P-B+A/2>0\).
The representative has relative norm precision \(P_0>D_1\);
even a change of sign gains \(v_F(2)\ge B>D_1\).
Thus the norm can be replaced by \(V\) in the refinement
and in the squared phase by \(2P+d=M-A\), proving
\eqref{calc:181b}. For \(d<0\) this gives \(Q_\nu(V)\),
equal to one for \(q=0\).

\proofstep{2}{Test correction at the intrinsic dual grades}\hypertarget{proofstep:4555751}{}  First assume \(d\ge0\). For \eqref{calc:180e} put \(h_0=2C-R\). The two intrinsic grades are \(\lceil R\rceil,\ \lfloor h_0\rfloor+1\), dual including the end digits. The trace is ordinary for the scalar by \(R+B>C\). The polar calculation on the norm uses \(2R>C\) and \(3R>h_0\). The translate \(v y'>C/2\) changes the norm by order \(>C\) and the trace by \(>C/2+B\). The margins \(C+R-h_0=2R-C>0,\ R+C/2+B-h_0>0\) and \(R+C/2>C\) give constancy, including when \(M=3B\). The norm representative can be used at height \(j\) by \eqref{calc:130b}. At its centre the two copies of the scalar refinement give \(-x w_x^2\) in the exponent. The two other exponents sum to \(\alpha^2x^3(n+x^2)/D_x^3\), cancelling that value since \(v(px/n)>B\) and \(2R-h_0>-B\). The difference in scalar arguments has \(v(\Delta x/c)>B\) and \(v(\alpha(\Delta x)^2/n)>0\), giving \eqref{calc:180f}.

We give the passage to the compact expression in both
cases \(d\ge0\) and \(d<0\), for \(3B\le t<4B\). Use \eqref{calc:149c}
in one quartic throughout this calculation. Let
\(\mathcal F\) be \eqref{calc:154a} with
\(R^G(x_A)\) in place of \(R_{x_A}\), and put
\(Q_\Gamma(V)=\psi_D(zV)/\Gamma(1+V)\).
We compare with this algebraic reference before identifying
the arithmetic factor. Set
\[
 a_*=\min(A,B),\quad i_*=\min(I,B),\quad
 r=t-2B,\quad h_\ell=r+\delta+a_*,\quad
 D_x=n+px+x^2 .
\]
The reductions of
\eqref{calc:154c} use only \(v(p/c)\ge B,\ r\ge B\)
and the four coefficient gains. They give
\[
 v(x_i/c)\ge\delta+a_*,\quad
 v(\Delta x/c)\ge r+2\delta+i_*>B,\quad
 v\Delta\ell\ge h_\ell>B .
\]
Thus the \(\xi\)-increment is ordinary, since \(r\ge C/2\).
Its nonlinear terms vanish by \(2r+\delta>C\).
In the rank-two scalar comparison at \(x_N\), use
\eqref{calc:105l} with \(R_{x_N}\) in the defining
denominator of \(E_A\), before comparing the two shifts.
For \(u=-\alpha x_N/(D_{x_N}+\alpha x_N)\) this gives
\[
 \frac{\lambda_N(GZ(c_N))}
      {\xi(GZ(c))\kappa(G\ell_A)}
 =\kappa(\ell_N/\ell_A)
   \xi\!\left(\frac{\ell_N(1+x_N/c)}{Z(c)}\right)
   \frac{\eta(1+u)}{R_{x_N}} .
\]
This uses the central restriction and \(-v x_N<t\).
Inverting the last factor leaves
\(R_{x_N}Q_\eta(u)\psi_F(-x_Nu)\).
By \eqref{calc:149g}--\eqref{calc:149h} the logarithmic
derivative part of the inverse test character combines with
\(L_N/L_A\) to give \(\psi_D(zV)\); the other part gives
\(\psi_F(-\alpha x_A^2/D_{x_A})\). Consequently the compact
expression of \eqref{calc:149d} divided by \(\mathcal F\) is
\[
 Q_\Gamma(V)\,\kappa(\ell_N/\ell_A)\,
 \frac{R_{x_N}Q_\eta(u)}{R^G(x_A)}
 \psi_F\!\left(
  \frac{\alpha x_N^2}{D_{x_N}+\alpha x_N}
       -\frac{\alpha x_A^2}{D_{x_A}}\right).
\]
In particular this step does not assume that the source is
ordinary at \(V\).

All denominators in the exponent are units after division by
\(n\). Both \((x_N^2-x_A^2)/n\) and \(p\Delta x/n\) have
order \(>2B\), by \(v(\Delta x/c)>B,\ v_F(2)\ge B\).
Also \(v u\ge h_\ell\).
When \(d<0\) we have \(h_\ell>2B\). Indeed if \(A<B\)
use \(t+\delta+A\ge M+A>4B\); if \(A\ge B\)
use \(t\ge3B,\ \delta>0\). Thus the displayed exponent
vanishes and the quadratic character is one.
Both scalar heights are \(<2r\) by the same inequality.
The common support calculation with \(g=2B\) gives the
two shifted phases on intrinsic grade \(2B\), dual to
\(2r+1\). They differ by
\(\psi_F(-\Delta x\,N_{H/F}y)=1\) there, since
\(v\Delta x>-2B\). Thus \(R_{x_N}=R^G(x_A)\), and
\(Q_\eta(u)=1\) since \(2B>t/2\).
The compact quotient is exactly \(Q_\Gamma(V)\), also
when \(k\le3B\). For equal increments,
\(4vV=4(P+M-k)\ge4B+1>\max(4I+1,2)\), since
either \(M>3B\) or \(M>k\) and the orders are quarter-integral.
Thus \eqref{calc:139d} (or \eqref{calc:112a} for \(w=1\))
identifies \(Q_\Gamma(V)=Q_\nu(V)\).
For \eqref{calc:182d} the same follows from
\(vV\ge P>2C_{\rm rel}\) and the kernel \eqref{calc:182f}.

For \(d\ge0\), \eqref{calc:180e}--\eqref{calc:180f}
apply to the shifted quotient. Linearize \(\kappa\) on
\(v>B\) and expand the first denominator once in
\(\alpha x_N/D_{x_N}\). Its square has order \(>2B\).
The cubic term permits replacing \(x_N\) by \(x_A\):
the error has order \(>t-4B+2(\delta+A)+B>0\).
Dropping \(px_A/n\) in that term gains \(>B\) over
\(t-4B+3(\delta+A)>-B\). The remaining ground exponent is
\[
 \frac{\alpha\,\Delta\ell}{\ell_A}
 +\frac{\alpha\,\Delta x\,x_A}{n+x_A^2}
 -\frac{\alpha^2x_A^3}{(n+x_A^2)^2}.
\]
Each term has order \(>-B\), so its sign can be changed
in the additive character.

\proofstep{3}{Polynomial identity for both depth orders}\hypertarget{proofstep:4556636}{}  Work after clearing the normalized unit denominators. Reduce the Laurent polynomial \(Z(c)\) of \eqref{calc:149c} in \(c^2=pc+n\) in characteristic two, writing it as \(\ell+T/c\). At \(p=0\) put \(x'=T/\ell\). In either depth order
\begin{equation*}
\fitmath{.987\linewidth}{\partial_p\ell=\partial_n T,\qquad
  \partial_p T=n\partial_n\ell .}
\end{equation*}
Indeed for \(c^{2a}\) the first-order term in \(p\) is \(a n^a/c\), and for \(c^{2a+1}\) it is \((a+1)n^a\), for every integer \(a\), including negative powers. Therefore the three terms left after the test cancellation, divided by \(\alpha^2\), are
\begin{equation*}
\fitmath{.987\linewidth}{\frac{\partial_n T}{\ell}
  +\frac{(n\partial_n\ell+x'\partial_nT)x'}{\ell(n+x'^2)}
  +\frac{x'^3}{(n+x'^2)^2}
   =\partial_n\!\left(\frac{nx'}{n+x'^2}\right).}
\end{equation*}
Taking the logarithmic derivative in \(c\) before reduction modulo \(c^2=n\) is legitimate since the derivative of this relation is zero. The two Laurent polynomials differ by the monomial \(c^4/N_D z\), with zero logarithmic derivative. Equating the coefficient of \(c\) in \(c\,Z'(c)/Z(c)\) gives \(x'/(n+x'^2)=\sum_i z_i/(z_i^2+n)\), so the last derivative is \(\sum_i z_i^3/(z_i^2+n)^2\), precisely \(J\).

For the lift, the scaled trace and its change have orders
at least \(B,r\ge B\), and the four normalized gains are
\(\delta+A,2\delta+I,3\delta+A,4\delta\), all positive.
Thus at \(p=0\) the reductions modulo two give \(\ell_A,x_A/c\)
with errors of order \(>B\). In the differences, terms
of degree at least two in the scaled trace, and first-order
terms divisible by two, have order \(>2B\). Division by
the principal unit \(\ell\) preserves these precisions:
the error in a denominator of order \(>B\) multiplies
a change of order \(>B\). These bounds suffice for the
three terms just displayed, by the same cubic estimate.

More explicitly, choose the integral lifts \(L,T\) of
\(\ell,T\) at \(p=0\) as in \eqref{calc:180g} and
\eqref{calc:181c}; in the lower order \(T=nT_0\).
Write \(H_0=L^2+T^2/n\). Clearing the three-term
derivative expression by the unit \(LH_0^2\) gives
\[
 \dot T H_0^2+
 (LT\dot L+T^2\dot T/n)H_0+L^2T^3/n^2 ,
 \qquad \dot L=\partial_n L,\quad\dot T=\partial_n T .
\]
This is polynomial in \(n\) below since \(n\mid T\), and
in \(1/n\) above since \(\partial_n=-(1/n)^2\partial_{1/n}\).
On the trace side clear the unit
\(\prod_i(1+n/z_i^2)^2\) below or
\(\prod_i(1+z_i^2/n)^2\) above. The cleared difference
is twice an integral symmetric polynomial by the identity
in characteristic two. Expressing its half in the elementary
coefficients preserves integrality and weight. Below, weight
one in the reciprocals, with \(n\) of weight \(-2\),
forces a monomial containing \(n^a\) to have root degree
\(2a+1\) and thus an odd coefficient. Its order is at
least \(k+2a\delta+A\). Above, weight minus one in the
roots forces degree \(2a-1\) with \(n^{-a}\), so \(a\ge1\)
and the same bound holds. Restoring \(2\alpha^2\)
gives margins at least \(e-d\) below and \(e-d+\delta\)
above, both positive since \(d\le B-A<B\le e\).
This proves equality of the remaining phases over \(F\).
\end{proof}

\noindent\textit{The complementary range at \(s>6w\).}
Take a totally ramified quartic \(D/F\) with the paired
presentation of \eqref{calc:112a} at odd \(s>6w\).
Let the ramified quadratic core have break \(j\) in its
inducing field and odd Swan conductor \(3j\le b<4j\).
Write \(B=j/2,\ t=b/2,\ D_0=s/4,\ k=\max(D_0,h)\),
where \(h\) is the scalar height. We prove the signed comparison
for \(k\le4B\). This includes the whole range \(4k\le b+4j\),
since then \(k\le t/2+2B<4B\).
It includes the lower order \(t<k\) below the bound of
Proposition~\ref{calcs:D1.54}, as well as equality there.
Since \(b\) is odd, equality in \(4k=b+4j\) requires \(k=D_0\).
The depths \(k,t\) are distinct since \(k\) is integral or
an odd quarter and \(t\) is half an odd integer.

Move a scalar below \(D_0\) to the source, using the scalar
equivariance of \eqref{calc:112a}. For \(D_0<h<t\) absorb it in
the test and reset \(k=D_0\). This preserves the inducing field
and the odd core Swan conductor. Thus \(q=0\) or \(h=k>t,D_0\).
Choose the true arithmetic coefficient on
\(U_D^{\lfloor(s-w)/2\rfloor+1}\) and use the inverse of
\eqref{calc:112a} at this coefficient. The inverse on classes
identifies the resulting compact source, including after a
lower twist. Choose a true coefficient \(c\) for the resulting
arithmetic test line. Use the genuine compact companion column
\eqref{calc:149b}, obtained from the rank-two standard factors.

If \(k<2B\), necessarily \(k=D_0<t\) after these moves.
The direct stability calculation in Lemma~\ref{calcs:D5.25}
applies since \(j>D_0,\ t+B\ge4B>2D_0\). Indeed the
inducing character has Swan \(2t-j>2D_0\), and the compact
reciprocal trace and norm have orders at least \(t+B>2D_0\)
and \(2t>3D_0\). This uses only \(t\ge3B\) from the break
bound and the matched determinant and standard factors.
Equality \(k=2B\) is excluded by \(t\ge3B\) and oddness of \(s\).

Now \(k>2B\). For the least quartic increment \(a\) put
\(I=a/2,\ A=w/4\) and \(M=\max(k,t)\). Then
\[
  0<I<A,\qquad 6A<D_0\le M\le4B,\qquad
  A<2B/3,\qquad P=M-2B\ge M/3>2A .
\]
In particular \(j>(w-a)/2\), so the ramification argument
of \eqref{calc:155c} gives the joint field and both minor gains
\(I,I/2\). This holds also for a quartic with an intermediate
quadratic. In the notation of Lemma~\ref{calcs:D3.39} we have
\[
 d=4B-M-A\le B-A,\qquad
 D_1<P_0=B-A+I/2<L_D=B-A/2 .
\]
Indeed \(d<P_0\), and \(2P_0-(4B-M-I)=P-2(A-I)>0\)
for the additional scalar bound. The source prescription is
the Gaussian one of \eqref{calc:112a}. Its offset and the one
on the joint domain can be chosen together by first taking
the quadratic refinement on the larger ideal. The product bounds
there are those of \eqref{calc:112a} or of the common support
calculation preceding Proposition~\ref{calcs:D3.37}.

Put \(z=\beta+q,\ \nu=\theta\chi_D,\ \Gamma=\Lambda\chi_D\)
and \(V=\alpha z/(z^2+pz+n)\), with \(p=\Tr_H c,\ n=N_H c\).
We can therefore use the two averages in the proof of
Lemma~\ref{calcs:D3.39} directly. The norm representative uses
\(k>2B\), and the second norm evaluation uses
\(2P+W-k\ge P-B+A/2>0\).
At \(M=t=3B\) keep \eqref{calc:193c} until the second average.
The selected centre has order \(X+(M-k)/2>X\) and the
error has order \(>X+D_1/2\), so this factor is one.
When \(j=2e\) the endpoint \(t=3B\) is excluded by parity.
All other estimates use \(e\ge B\), including
\(e-d\ge A>0\).

Use the same formal expression \(\mathcal F\) as in that
proof, with the ground factor \(\kappa(G\ell_A)\).
On the arithmetic side it follows from
\eqref{calc:108f}--\eqref{calc:109i} with the chosen offsets,
as in the argument following \eqref{calc:155f}.
With the convention of \eqref{calc:149d}, for \(k>t\)
compare the full roots with \(\mathcal F\) and then divide all
three expressions by the square of the translated source
standard factor as in \eqref{calc:170a}. For \(k<t\) divide
the two roots by the fourth power of the test standard factor.
Here \(\mathcal F\) already has this normalization.
The arithmetic and compact corrections to the common
expression are respectively
\[
 Q_\nu(V)\,\Omega,\qquad Q_\Gamma(V)\,\Omega,\qquad
 \Omega=
 \begin{cases}
 \psi_F\!\left(\alpha^2\Tr_{D/F}
          \frac{z^3}{(z^2+n)^2}\right),&d\ge0,\\
 1,&d<0 .
 \end{cases}
\]
For \(d\ge0\) the test correction uses \eqref{calc:180e}
and \eqref{calc:180f} before lifting the derivative identity.
For \(d<0\) the two shifts agree on intrinsic test grade
\(2B\), dual to \(2(t-2B)+1\).
Finally \(vV=P+M-k>2A\), so \(4vV>2w\) and
\eqref{calc:112a} gives \(Q_\Gamma(V)=Q_\nu(V)\), also
with a dominating scalar. This proves equality with sign
without an ordinary-law assumption at \(V\).

For a defining field without a quadratic intermediate this
also completes the primitive quadratic tests at \(s>6w\).
Write \(b_0\) for the primitive core Swan conductor.
Proposition~\ref{calcs:D1.52} treats \(3k>2b_0\).
Otherwise take its tame cubic \(K/F\), of ramification
index \(\rho\). Over \(K\) we have
\[
 s'=\rho s>6\rho w,\qquad b'=\rho b_0=3j',\qquad
 k'=\rho k\le 2j' .
\]
The true arithmetic coefficient persists on the norm
pullback by the tame trace and higher norm bounds.
Apply \eqref{calc:112a} over \(K\) to that line in \(DK\),
whose wild different is \(\rho w\). The preceding comparison
allows a quadratic intermediate in \(DK/K\). First compute
over \(K\) with its own quadratic column \eqref{calc:149b}.
Having established equality on these isomorphism classes, we
may use the embedded test coefficient of
Proposition~\ref{prop:tamelabel} to descend. The columns need
not coincide. When a scalar was absorbed into the test, it
is this translated test that supplies the upper reference. On the source the scalar proof of
\eqref{calc:154i} uses only the common coefficient, the
matched scalar endpoints and generation by \eqref{calc:107q}.
Thus both compact unit values on embedded arguments cube,
and the central factors cube by norm restriction.
The normalized quotients with the references of \eqref{calc:170a}
therefore cube on the compact side and, by
Lemma~\ref{calcs:D3.49}, on the arithmetic side.
The same determinant normalization makes both quotients
of two-power order, so equality descends. Together with
Proposition~\ref{calcs:D1.50} for \(b>4j\) and
Lemma~\ref{calcs:D1.53} for \(k>2j,\ 3j\le b<4j\),
this accounts for all ramified odd cores and their translates
for these defining fields.

\subsection{Descent of primitive tests and strict pairs}

\begin{proposition}[Primitive tests by odd tame descent]\label{calcs:D3.40}
Let \(s>12e\) be odd. For either source family, the signed
comparison for a primitive quadratic core and any scalar
translate follows from the induced comparison over its tame
cubic at the scaled breaks and depths. For strict pairs the
conclusion is conditional on that induced comparison. For equal
increments all signed tests agree on the entire scalar orbit.
\end{proposition}
\begin{proof}
For strict pairs the induced comparison must hold at the
scaled data. A result for a single value of \(16e-s\) need
not apply over a ramified cubic. At each tame extension we
construct a genuine local compact
presentation over the larger field by its own correspondence.

\proofstep{1}{Rank-two coefficient under odd tame extension}\hypertarget{proofstep:4560897}{} 

Suppose that \(V\) is an irreducible quadratic parameter of
odd Swan over a dyadic field \(L\), and \(L'/L\) is tame
of odd degree. We use additive characters of conductor one
related by the trace. Given any actual compact coefficient
\(c\) for \(V\), the representation corresponding to \(V_{L'}\)
in rank two has a compact presentation at the same \(c\).
The field used here is the compositum with \(L'\).

This is the uniform tame lifting lemma of Proposition~\ref{prop:tamelabel}.
More precisely, put $E=L[c]$, $E'=EL'$, and
$\delta=\det\Ind_{W_{L'}}^{W_L}1$. For the
extended label $\lambda$ the lifted label is
\[
 \lambda'(x)=\delta(\varpi_L)^{v_{E'}(x)}
                 \lambda(N_{E'/E}x).
\]
Here $\delta$ is unramified, even for a nonnormal step. Thus an
embedded unit has label raised to $[L':L]$ since $E,L'$ are
linearly disjoint. For absolute factors the valuation sign stays.

We also record the precision for an arbitrary upstairs coefficient
$c'$. Write $S=2h+1=e(L'/L)\Sw(V)$ and let $p',n'$ and $p,n$
denote the traces and norms of $c'$ and $c$ over $L'$. In
the intrinsic valuation,

\begin{equation}\label{calc:182a}
\fitmath{.86\linewidth}{v(p'-p)\ge-S/4,\qquad
            v(n'-n)\ge-3S/4 .}
\end{equation}
Indeed the ordinary criterion in Proposition~\ref{prop:tamelabel}, now
over $L'$, gives $v(p'-p)\ge-\lfloor h/2\rfloor$ by the centre.
The scalar twists trivial on $U_{L'}^{\lfloor h/2\rfloor+1}$
give $n'/n\in U_{L'}^{\lfloor h/2\rfloor+1}$ by duality.
Since $v(n)=-S$ and $\lfloor h/2\rfloor+1=\lceil S/4\rceil$,
these imply both bounds.

\proofstep{2}{The quartic presentation and embedded units}\hypertarget{proofstep:4562543}{} 

Take \(K/F\) as in Proposition~\ref{calcs:D1.52} with \(T_K\) induced, where \(T\)
is the primitive core, and move lower scalars to the source
first. Write \(D,\beta,\Lambda\) for the genuine ground
compact field, coefficient and label.
For equal increments use the true arithmetic coefficient
\(\beta\) on the inducing field as in Proposition~\ref{calc:131a}.
For \(r=e(K/F)\) the wild different becomes \(rw\) by
transitivity, since \(D\) and \(K\) are linearly disjoint
and \(DK/D\) is tame of ramification index \(r\). The pulled-back
line is ordinary at \(\beta\) on intrinsic grades
\(n>r(s-w)/2\). Indeed the tame trace to \(D\) reaches
grade \(\lceil n/r\rceil>(s-w)/2\) and all higher norm
terms have grade at least \(\lceil2n/r\rceil>s-w\).
In particular if \(w=1\) the original ordinary group is
\(U_D^{(s+1)/2}\), and this argument uses the same arithmetic
line as \eqref{calc:112a}. The Swan and increments scale by the odd
ramification index, and \eqref{eq:calculation-77} gives the restricted source
its own compact label over \(K\) on \(DK\) at \(\beta\).

For strict pairs take the enhanced presentation \eqref{calc:137b}
with first field \(P\) and break \(i\), and arithmetic
rank-two block \(V\) over \(P\). Under restriction to
\(K\) the source is induced from \(V_{PK}\) over \(PK\).
Apply \eqref{calc:182a} over \(PK/P\) with ground compact coefficient
\(\pi_P^i\beta\) for the conductor-one character
\(\psi_P(\pi_P^{-i}\cdot)\), whose tame pullback has the
same normalization. This gives a genuine relative type
on \(DK\) at \(\pi_P^i\beta\). The two breaks scale
by the tame ramification index, so the inverse on enhanced
labels of Proposition~\ref{calc:130}, \eqref{calc:136a}, Proposition~\ref{calcs:D2.16} constructs the quartic at the
raw coefficient \(\beta\) on \(DK\).

Write \(\Lambda_K\) for the resulting label in either case.
For a dominating scalar \(\chi\) with ordinary coefficient
\(q\), or \(q=0,\chi=1\) otherwise, put
\begin{equation*}
\fitmath{.987\linewidth}{z=\beta+q,\qquad
 \Gamma=\Lambda\chi_D,\qquad \Gamma_K=\Lambda_K(\chi_K)_{DK}.}
\end{equation*}
Then
\begin{equation}\label{calc:182b}
\fitmath{.86\linewidth}{\Gamma_K(u)=\Gamma(u)^3\qquad(u\in\OO_D^\times).}
\end{equation}
Indeed the proof of \eqref{calc:154i} needs only the same compact
coefficient and the two signed scalar comparisons.
We use the normalized standard quotient over the untwisted
quartic below its depth, and over the fourth power of the
scalar root above it. Over \(K\) each quotient is the cube
of its ground value by tame induction in virtual dimension
zero. The compact formulas give the assertion before
translation on \(1+x/\beta\) below and \(1+\beta/x\)
above, for ground scalar coefficients \(x\).
Ground units use the determinants. Every positive odd
grade below \(s\) is reached, and the grades congruent
to two modulo four use \eqref{calc:107q}. Both labels kill the
embedded \(U_D^s\) by their ordinary laws. The translating
characters now use norm transitivity.

\proofstep{3}{Test compatibility and odd tame descent}\hypertarget{proofstep:4565127}{} 

Set \(t=\Sw(T)/2\),
\(k=\max(s/4,-v_F q)\) with \(k=s/4\) when \(q=0\).
By \eqref{calc:129a}, \(k>t\). For the genuine compact test over
\(F\) write \(c,\lambda\) for its coefficient and label,
\(H_N\) for its field and \(p,n\) for the trace and norm
of \(c\). We use \eqref{calc:182a} to present the genuine compact test
for \(T_K\) at \(c\) on \(H_N K\) with label \(\lambda_*\).
For
\(U=1+p/z+n/z^2,\qquad Z(X)=N_{D/F}(1+X/z)\)
we need only
\begin{equation}\label{calc:182c}
\fitmath{.86\linewidth}{\lambda_*(Z(c))=\lambda(Z(c))^3 .}
\end{equation}
Indeed $Z(c)$ is principal since $v_F(c/z)=k-t>0$.
The unit assertion preceding \eqref{calc:182a}
therefore gives \eqref{calc:182c} directly.

After division by the square of the translated quartic
standard root, the compact factor \eqref{calc:103d} over \(K\) is
therefore precisely the cube of the ground one, by
\eqref{calc:182b} on \(U\), \eqref{calc:182c}, and the determinant restriction
on \(N_{D/F}z\). The arithmetic relative factor over
\(K\) is likewise the cube by \(k>t\) and tame induction.
If the induced comparison holds for this restricted pair,
the two-power normalization and odd-degree descent of
Proposition~\ref{calcs:D1.52} give the signed ground identity. The induced
comparison is intrinsic and may use its own preferred
test presentation. For equal increments the induced comparison
follows from Propositions~\ref{calcs:D3.37} and~\ref{calcs:D3.38}
and the earlier induced ranges. Proposition~\ref{calc:146h}
supplies the determinant, inverse on the indicated classes, and
scalar and unramified tests.
\end{proof}

\begin{proposition}[Strict pairs with the largest test break]\label{calcs:D3.41}
Let \(i<b'\) be the strict-pair breaks of \eqref{calc:137b}, and put \(D_0=s/4\). Suppose \(s>12e\) is odd and \(D_0>2e+b'/2\). Every least-break ramified inducing test satisfying
\begin{equation}\label{calc:182d}
\fitmath{.86\linewidth}{j>(i+b')/2}
\end{equation}
and every scalar translate agrees with sign. The same assertion holds for primitive tests when \(j=b/3\). In particular, all signed tests on the orbit agree if
\begin{equation}\label{calc:182e}
\fitmath{.86\linewidth}{{\qquad D_0>\max(3e,\ 2e+b'/2,\ i+b') .\qquad}}
\end{equation}
\end{proposition}
\begin{proof}
Put \(I=i/2\), \(C=b'/4\), and \(A=I+C=w/4\). For primitive tests use Proposition~\ref{calcs:D3.40}. In \eqref{calc:182d} assume \(i<2e\), which follows from its strict
inequality and \(j\le2e\) since \(b'>i\).
The case \(D_0>4e\) is already known. Otherwise \(C<e\),
so \(b'\) is odd. We have \(D_0>I+3C\) and \(D_0>2A\).
In particular \(s-2i>3b'\), so the relative induction uses
the same break by \eqref{calc:134b}, \eqref{calc:140a}. We apply Proposition~\ref{calc:131} with
\(K=\max(b',\lceil w/2\rceil)\), \(f=K/4\).
Here \(4f<D_0\) by \(i\le2e-1\) and \(2e+2C<D_0\).
As in Proposition~\ref{calcs:D2.16} the two constructions are compatible.

\proofstep{1}{A sharper kernel on strict pairs}\hypertarget{proofstep:4568504}{} 

At the true arithmetic coefficient one has
\begin{equation}\label{calc:182f}
\fitmath{.86\linewidth}{\mu=\theta/\Lambda,\qquad
           \mu(1+u)=1\quad\text{if } v u>2C .}
\end{equation}
If \(K=b'\) this is Proposition~\ref{calc:131}. In general the second coefficient
gain is \(I\) in ground orders by \eqref{calc:139c}. As in \eqref{calc:139d}
use the closer pair of dual grades
\(I_N=\lfloor N/2-i\rfloor+1,\qquad L_N=\lceil N/2-w+i\rceil\)
in the two Fourier quotients of \eqref{calc:118c}, with \(N=s\) or
\(4h'\) for the upper scalar. Indeed \(w-K\le2i<w\), so
the new \(I_N\) is at least the ordinary midpoint and at
most the old \(I_N\), and \(2 I_N+2i>N,\ L_N+w>N/2\).
The upper translation uses \(L_s+4h'-s\ge L_{4h'}\).
The formal odd-line exponents at grade \(v_0\), including
changes of this grade, are bounded below in quartic grades by
\(-s+v_0+2L_s+2i\ge v_0-2b'.\)
The cubic correction dies already on grade \(w-K\le2i\).
From \eqref{calc:131f}, \(v d_1\ge-A+I/2\) since the character at one
is trivial on orders \(>-I/2\). Thus the norm exponent
at an odd increment or change of grade \(v_0\) has quartic
grade at least \(s+v_0-4w+4i=s-2w+v_0-2b'\).
This uses the same two expansions in the scalar and its
reciprocal as in \eqref{calc:139d}. Ground units of order \(>2C\)
are killed by \(\omega_{D/R}|_{F^\times}\), with \(R/F\)
the first quadratic field. At grade \(v_0>2b'\) congruent
to two modulo four, use \eqref{calc:107q} with grades one and
\(v_0-1>2b'\), since \(b'\) is odd. This proves \eqref{calc:182f}.

\proofstep{2}{Signed comparison using the strict-pair kernel}\hypertarget{proofstep:4570087}{} 

By Proposition~\ref{calcs:D3.6} we need only \(3B\le t=b/2<4B\) and
\(M=\max(k,t)\le4B\) where \(B=j/2,\ k=\max(D_0,h)\).
Write \(z,\nu,\Gamma,Q,V\) as in Proposition~\ref{calcs:D3.38}. Condition \eqref{calc:182d}
says
\(P_0=B-A+I/2>0,\qquad P=M-2B>2C .\)
The second bound uses \(D_0>2e+2C\). In particular the
character in \eqref{calc:182f} is trivial on \(1+V\). The test
exceeds the last permutation break by \eqref{calc:124a}, so the
unchanged increments, trace gains \eqref{calc:155c} and minor gain
\(I/2\) over \(H\) hold even if \(A\ge B\).
The two source supplements at \(Q\) are one. In fact
\(M+B>4B>2I+4C=4A-2I\) kills the norm by the bound on
\(d_1\) above. The squared sum of \eqref{calc:125c} has order at least
\(\min(M+B,D_0+A-f)>I+4C=4A-3I\), since \(D_0>4f,\ f\ge C\).
Here use the trace of the geometric expansion in the strict
depth order, as in \eqref{calc:157b}. This kills the cubic as well.

Put \(d=4B-M-A\). If \(d\ge0\), the calculations in the proofs
of Propositions~\ref{calcs:D3.37} and~\ref{calcs:D3.38} apply.
The only precision in \eqref{calc:181b} that used \(I=2A/3\) was
\(\max(d,(A+d-I)/2)<P_0 .\)
The first bound follows from \(A+d<B\), and the second
is precisely \(P>2C\). All coefficient arguments in \eqref{calc:180a}
and \eqref{calc:181c} use only the odd gains \(A\) and the second
gain \(I\). This proves the remaining assertions for
\(d\ge0\).

For \(d<0\), \(A\) can exceed \(B\). We give the changes
to the proof to cover that range. We use
\(X=M/2-B,\ Y=(M-A)/2,\ W=B+A/2,\ L_D=B-A/2\).
Here \(A<2B,\ X<Y<P=2X\).
At \(v y>Y\) the source trace reaches its ordinary group
since the gain is \(L_D>0\); the source norm is killed.
The test second term has order \(>M-A+I/2>M-B\).
In the ground second term the two gains are \(A,2B-A+I\),
both at least \(A\). The other ordinary bounds use
\(2A<M,\ 3Y+W>M\). Thus \eqref{calc:155d} applies.
On \(v y\ge X\) the source trace reaches \(Y\), hence
\eqref{calc:131e}, with the cubic killed by \(3Y+A>M\).
For its scalar norm use \(Y+A>M/2,\ 2Y+I>M/2,\ 4Y>M\).
Thus \(Q_\nu\) is the exact quadratic refinement on orders
\(\ge Y\). The test trace has intrinsic grade
\(\ge P+A>j\), and \(P>(M-B)/2,\ 4X+B>M\).
Since \(3X+W>M\), the entire quotient of joint
integrands is just \(Q_\nu(N_{E/D}y)\).

If \(q=0\) this is one. Otherwise put
\(D_1=\max(0,(A+d-I)/2)<P_0\). Repeat the average of
\eqref{calc:181b} on \(v y'\ge Y-D_1/2\). It is valid since
\(P_0<L_D,\ P_0<B,\ 2(B-A)+I=2P_0>D_1\).
The norm variation at precision \(>X+D_1/2\) is
\(>P+D_1\), where the refinement is one by
\(2P+2D_1+I\ge M\). Its polar is killed by \(P>Y\).
The representative \eqref{calc:159c} has relative norm precision
\(P_0\) by the proof of \eqref{calc:176b}, since \(B>I,\ 4k>4j\).
Thus the quotient is \(Q_\nu(V)\). The test quotient
is the ordinary one of \eqref{calc:155a} and the same differential as
\eqref{calc:154a} applies with \(u=\min(A,B),\ v_2=\min(I,B)\);
indeed \(M+u>4B\). Retaining the source unit
gives precisely \(Q_\nu(V)\) on the compact side by
\eqref{calc:182f}. This proves \eqref{calc:182d}.

Finally under \eqref{calc:182e} every remaining induced test after
Proposition~\ref{calcs:D3.6} has \(2j\ge D_0>i+b'\). The same argument over
the tame cubic handles the primitive tests because the
inequalities are homogeneous and Proposition~\ref{calcs:D3.40} identifies the
required type and unit values. The other tests are in
Proposition~\ref{calc:146h}. This proves \eqref{calc:182e}.
\end{proof}

\begin{proposition}[Near-maximal relative break with smaller first break]\label{calcs:D3.42}
For \(e\ge2\) and \(s=16e-5\), every strict-pair source with
\(i\le2e-3\) and \(b'=4e-1\) satisfies all signed tests induced
from ramified quadratics, including every scalar translate.
\end{proposition}
\begin{proof}
Here \(i\) is odd. We use Proposition~\ref{calcs:D2.16} over the first quadratic \(R/F\).
The relative Swan \(S=s-2i\ge12e+1\) exceeds \(3b'\),
so \eqref{calc:140b} and \eqref{calc:134b} give a least-break induction of relative
break \(b'\), also after any lower scalar move. Write \(D/R\)
for its field, \(\theta\) for its line, \(\beta\) for a true
ordinary coefficient and \(P(X)=N_D(X-\beta)\). We use the notation
\begin{equation*}
\fitmath{.987\linewidth}{\begin{gathered}
 D_0=s/4=4e-5/4,\quad n=(s+1)/2=8e-2,\quad
 K=4e-1,\quad G=2i,\quad H_0=K+i,\quad w=K+G,\\
 f=C=K/4=e-1/4,\qquad I=i/2\le e-3/2,\qquad A=I+f=w/4 .
 \end{gathered}}
\end{equation*}
Write \(\partial=4v_F\) for quartic grades, using raw traces.

\proofstep{1}{Only a linear displacement}\hypertarget{proofstep:4574797}{} 

The compact coefficient \(\gamma\) can be taken with polynomial
\begin{equation*}
\fitmath{.86\linewidth}{P_*(X)=P(X)+H_*(X),\qquad H_*(X)=a_1 X,\qquad
                4v_Fa_1+3s\ge8e-3=n-1 .}
\end{equation*}
Indeed \(3K<S<4K\), so \eqref{calc:149b} over \(R\) gives \eqref{calc:161c}
with \(v_R\delta=-K-i,\ v_Rp=(-s+K)/2=-6e+2,\ v_Ru=-s\).
The cubic coefficient change has order at least \(-2e+1\)
and the linear one at least \(-10e+3\) by the trace ideal.
In degree two the orders are at least \(-5e+2\) for the
trace and \(-6e+4\) for the norm. Only the linear coefficient
can therefore have excess below \(n\). As in \eqref{calc:161b} use
power-basis transport after scaling the root by
\(\pi_F^{4e-1}\), since \(-s\equiv1\pmod4\).
The different is unchanged by \(n-1>w\). In particular
\(\Tr\gamma=\Tr\beta\).
Write \(\Lambda_*\) for the compact label at \(\gamma\).

\proofstep{2}{Scalar error on the first unit grade}\hypertarget{proofstep:4575739}{} 

We use the formal character \(r_0\) of \eqref{calc:107c} and the two
supplements \(\delta_0\) of \eqref{calc:122h} on \(D\). Let
\(X_y=H_*(-y)/P(-y)\). We will show that
\(\mu=r_0\delta_0\) is a character and that for a scalar \(t\)
\begin{equation}\label{calc:183c}
\fitmath{.86\linewidth}{\frac{\theta(\beta+t)}{\Lambda_*(\gamma+t)}
      =\mu(\beta+t)\,\zeta(\beta+t)\,\psi_F(tX_t),}
\end{equation}
where \(\zeta\) is trivial on \(F^\times,\beta,U_D^2\).
In particular we need no formula for its coefficient.

We use \eqref{calc:131b}--\eqref{calc:131f} at this \(K,G\), since \(w>2G,\ 4e>G\).
For $h=-v_Ft$, the grades at $N=s$ are
\[
 (I_s,L_s,J_s,L'_s)=(8e-2-i,\,4e-1-i,\,6e-1-i,\,6e-2-i).
\]
At $N=4K$ they are
\[
 (I_{4K},L_{4K},J_{4K},L'_{4K})
 =(8e-1-i,\,4e-1-i,\,6e-1-i,\,6e-1-i).
\]
For \(N=4h\ge4K\) add \(2(h-K)\) to each component of the grade vector at $4K$.
Both sets of grades give \(2L\ge J,\ 4L>N/2\) and
\(\min(4L+w,2L+L'+w,3L+w+G,2L+2L'+G,4L')>N .\)
For example \(3L+w+G-4K=i\) at $N=4K$.
The possible equality \(2L+G=N/2\) at \(4K\) is strict
for the second minor, which is ground and has quartic
grade divisible by four. The ordinary estimates at \(I_N\)
are strict. This proves \eqref{calc:122f}, including at \(h=K\).
The change of scalar norm argument is ordinary since
\begin{equation*}
\fitmath{.987\linewidth}{v_F X_t\ge 2e-3/4+
 \begin{cases}D_0-h&h<D_0,\\3(h-D_0)&h>D_0\end{cases}
 \quad>h/2 .}
\end{equation*}
The trace is unchanged. As in \eqref{calc:162a} these facts give \eqref{calc:183c}
with \(\zeta=1\) unless \(h=K\): the margins
\(N-3h-K,\ 2N-6h-2K\) in \eqref{calc:122h} are positive elsewhere.

Consider \(h=K\), the only principal line of grade one.
Choose the uniformizer \(a=\pi_F^{4e-1}\beta\) and put
\(\pi=-N_Da,\ T=\overline{\pi^K t}\). Write
\(r_t=A_0+B_0a^2\) as in \eqref{calc:122g} and
\(D_t=d(t)-r_t d_1\). By \eqref{calc:131f},
\begin{equation*}
\fitmath{.987\linewidth}{\partial(r_t d_1)\ge-2K-H_0,\qquad
 \partial D_t\ge-3K=-2K-H_0+i.}
\end{equation*}
At the indicated grades both residues are fixed multiples of
\(\sqrt T\), allowing zero. For the first this follows from
the leading odd digit. For the second test \eqref{calc:131f} on grade
\(2K-G\ge J_{4K}\). This is divisible by four since \(i\)
is odd, so ground \(y\) suffice on the residue quotient.
The difference of phases uses
\begin{equation*}
\fitmath{.987\linewidth}{y^2\big(6t-e_{2,D/F}(r_t)\big).}
\end{equation*}
Its residue is a fixed multiple of \(T\) times the square of
the residue of \(y\) after scaling. Indeed the term from
\(A_0^2+\pi B_0^2-t\) gains \(8e>2G\) after including the
factor six. The polar gains \(w>2G\). Only
\(B_0^2(e_2(a^2)-6\pi)\) can contribute, and the scaled
leading residue of \(B_0^2\) is \(T\). Duality in the residue
trace pairing, using \(-3K+2K-G=-w\), proves the assertion.

In replacing \(N_D d(t)\) by \(t^2 N_Dd_1\) the required
relative gain above \(4(-2K-H_0)\) in quartic grades is
strictly more than \(4i\). The norm approximation for
\(r_t\) itself is strict here: in \eqref{calc:122g} the even part
\(A_0\) is at least two grades deeper than the leading
part, so \(p_2 A_0 B_0/t\) gains more than \(G\).
Also \(4e>G\). The odd changes involving \(D_t\) gain
strictly more than \(4i\) by \(w>2G\).
The degree-two and degree-four changes can have equality.
Their residues scale by \(T^2\), by homogeneity of the
quartic norm and the two leading residues just computed.
Indeed increasing either input by one grade kills its effect
there by the same pure and polar bounds of \eqref{calc:131c}.
After multiplication by \(t/P(-t)\) this gives a residue
proportional to \(T^{-1}\), since \(P(-t)/t^4\) is principal.
For the cube, \(r_t^2/t-1\) gains \(G>i\), so only the term
\(3(r_t d_1)^2D_t\) can contribute. After division by
\((\beta+t)^2\) its residue on the last raw grade scales by
\(T^{-1/2}\). Both functions of \(T^{-1}\) are additive.
This gives precisely a character of the leading residue of
\(1+\beta/t\). Extend it trivially on \(\beta,F^\times\)
and \(U_D^2\). This is consistent since
\(\beta^4\) agrees with a ground element to relative grade
\(G\ge2\), and \(s\) is odd. This proves the error assertion
in \eqref{calc:183c}.

For the character assertion use \eqref{calc:107e}--\eqref{calc:107o}, \eqref{calc:114c} for
\(r_0\), and \eqref{calc:118b} for the norm term since
\(s-4H_0+w=4e-2-2i>0\).
In the projection \eqref{calc:122i} at precision \(G\), for an input
in \(U_D^G\) the sum \(S_0\) there has
\begin{equation*}
\fitmath{.987\linewidth}{\partial S_0\ge\lceil(s+G)/2\rceil
                     =8e-2+i=3H_0-w .}
\end{equation*}
This is strict by parity as in \eqref{calc:162a}. Each summand has
grade at least \(8e-2\), and agrees with an element of
\(F+F\beta^2\) to relative grade \(G\), by replacing
\((\beta+t)^{-2}\) by \((\beta^2+t^2)/(b_4+t^4)\)
and reducing powers of \(\beta^4\). Hence the odd grade
\(8e-2+i\) cannot occur. This proves the exact cubic
relations and the asserted character construction.

\proofstep{3}{Transport to the arithmetic coefficient}\hypertarget{proofstep:4580814}{} 

Let \(Q(X)=N_{H_N/F}(X+d_N)\) use the genuine compact test
and \(d_N=q+c_N\) as in \eqref{calc:161d}, after the moves of \eqref{calc:149a}.
Its normalized increments have weight at least two by \eqref{calc:163b}.
Choose the signed ground list there with \(f_0(\beta)=Q(\beta)\)
and put \(J=X^4(f_0/Q-1)/P\), of weight at least two.
Then \(\zeta(Q(\beta))=1\). For a ground shift,
\begin{equation*}
\fitmath{.987\linewidth}{tX_t=\Tr_{D/F}
       \frac{\beta H_*(\beta)}{P'(\beta)(\beta+t)}}
\end{equation*}
by partial fractions. At \(\gamma\) the error
\(f_0(\gamma)/Q(\gamma)-1=-H_*(\gamma)J(\gamma)/\gamma^4\)
has grade at least \(n+1\). Applying the ordinary label
gives the phase of \(-H_*(\gamma)J(\gamma)/\gamma^3\).
Its trace can be taken at \(\beta\) instead, since the
matrix comparison of \eqref{calc:163c} has grade at least
\(-s+2(n-1)+2=1\). This cancels the logarithmic derivative
error as in \eqref{calc:163a}, giving, for \(\Lambda_0=\theta/\mu\),
\begin{equation*}
\fitmath{.987\linewidth}{\frac{\Lambda_0(Q(\beta))}{\Lambda_*(Q(\gamma))}
                          =\psi_{H_N}(d_N X_{d_N}).}
\end{equation*}
The change of test factor, including the scalar by norm
transitivity, is exactly this phase. Indeed at \(M=D_0\)
the lower gap is at least \(1/4\), so
\(vX_{d_N}\ge2e-1/2>t/2\), where \(t=b/2\) now
denotes test depth. For \(M>D_0\) use
\(vX_{d_N}\ge2e-3/4+3(M-D_0)>M/2\).
Thus \eqref{calc:163d} is exact with no extra factor. We may use
the expression \(N_0\) on \(D\) with \(\Lambda_0\)
throughout, retaining the genuine compact test.

\proofstep{4}{The unit needed by the test differential}\hypertarget{proofstep:4582450}{} 

We record
\begin{equation}\label{calc:183d}
\fitmath{.86\linewidth}{\mu(U_D^{8e-1})=1,\qquad
 \mu(1+u\beta)=1\quad(\partial(u\beta)=8e-3,\ u\in F),\qquad
 \mu(1+\alpha/\beta)=1\quad(v_F\alpha=-2e).}
\end{equation}
In \eqref{calc:118c} the upper translation uses
\(L_s+4h-s\ge L_{4h}\) for \(h\ge K\). The bound at
odd grade \(m\) is \(m-8e+3\), so the first assertion follows
by \eqref{calc:107q}, the ground kernel \(U_F^{2e}\), and the two
supplements just proved. For the second assertion the norm and
cube are already trivial. At \(m=8e-3\) the exponent in the
second sum of \eqref{calc:118c} can contribute only on the first residue
of the summation lattice. Its polar is trivial by \(w>G\).
It therefore equals an additive linear phase represented in the
perfect pairing of \eqref{calc:118c} by a translation in grade \(I_s-1\).
There the quadratic refinement is one since \(I_s-1\ge J_s\).
Translation proves equality of the two sums. For the last
assertion use the lower scalar test as in Proposition~\ref{calcs:D3.35}, since
\(2L'_s+2i=12e-4>8e\), and \(\zeta\) is trivial there.

In particular for \(j=2e,\ q=0,\ M=D_0\), the increment
\(V=\alpha\beta/(\beta^2+p_T\beta+n_T)\) of \eqref{calc:154b}
has \(\mu(1+V)=1\). Indeed \(\partial(\alpha/\beta)=8e-5\),
and modulo grade \(8e-1\)
\((1+V)/(1+\alpha/\beta)-1\equiv-\alpha n_T/\beta^3 .\)
Here the gap is at least \(1/4\), the linear term gains the
additional \(e\), and the second power of the normalized norm
gains at least one in ground order. If the displayed term has
grade \(8e-3\), replace \(\beta^4\) by its ground approximation
to relative grade \(G\ge2\) and use \eqref{calc:183d}. Otherwise it is
already deeper than the cutoff. The line \(\theta\) is ordinary
there by \(8e-5>L'_s\).

\proofstep{5}{Joint quotient and scalar reference}\hypertarget{proofstep:4584259}{} 

Take the arithmetic test over \(H/F\) of least break \(j\),
with \(B=j/2,\ b\ge3j,\ t=b/2\), and write
\begin{equation*}
\fitmath{.987\linewidth}{E=D\otimes_F H,\quad d=c+q,\quad z=\beta+q,\quad
 z_E=\beta+d,\quad M=\max(D_0,t,h),\quad \lambda=M+v d .}
\end{equation*}
The scalar is absent or \(h>\max(t,D_0)\).
We have \(M+\lambda\ge4f\), since \(M=D_0\) implies
\(\lambda\ge1/4\) and otherwise \(M\ge4f\). We use the
actual offsets in \eqref{calc:164a}. Define
\begin{equation*}
\fitmath{.987\linewidth}{\mathcal R_c=
       \frac{K_E(\Phi,z_E)}
            {G_E(z_E,U)\,\delta_0(N_{E/D}z_E)} .}
\end{equation*}
Here \(\delta_0\) denotes the character of the two supplements.
We claim
\begin{equation}\label{calc:183e}
\fitmath{.86\linewidth}{\mathcal R_c=1\quad(h\ne K),\qquad
 \mathcal R_c=\mathcal R_0\quad(h=K),}
\end{equation}
where the subscript zero uses the trivial line over the same
\(H\), with \(c=0\) and zero test offset. For the second
identity it is enough to compare changes. This corresponds to
using the matched reducible test \(1+\omega_{H/F}\) as reference.

We use \(r,\ell,W,\Gamma\) of \eqref{calc:148b}, now with
\begin{equation*}
\fitmath{.987\linewidth}{X=(M-A-f)/2,\qquad Y=(M-W)/2,\qquad Z=M-W-X ,
 \qquad x_*=L/z_E}
\end{equation*}
where \(L\) represents \eqref{calc:127b}. We have \(r\le f=C\).
Equality is possible only when \(I=1/2,\ B=e\).
First let \(r<f\). Then
\begin{equation*}
\fitmath{.987\linewidth}{2\ell=r,\qquad \Gamma=I+r-B,\qquad
 f_1=f-r/2,\qquad p'=f-r>0 .}
\end{equation*}
In particular \(A+r\ge2B\). For \(B>I\) this follows
from \(f-B+I/2\ge0\), and otherwise from \(f>I\).
Apply \eqref{calc:174e} directly in the last quadratic extension
\(E/(R\otimes_F H)\). Its trace gain is \(f_1\), and
the two pieces of the second minor have gains
\(\Gamma,2f_1\), with \(\Gamma\le I<2f_1\).
The digit choice \(r_d\in E\) therefore gives
\begin{equation}\label{calc:183f}
\fitmath{.86\linewidth}{\begin{gathered}
 v(r_d^2/d-1)\ge f_1,\qquad
 v(N_{E/H}r_d/d^2-1)\ge D_1:=\min(\Gamma+f_1,2f_1),\\
 v(T_2(r_d y)-dT_2(y))\ge 2v y+v d+D_1,\\
 v(x_*-x_a)\ge X+p'/2,\qquad
 x_a=d_1 r_d/z_E,\qquad v x_a\ge X+\lambda/2 .                 
 \end{gathered}}
\end{equation}
Indeed \(D_1\ge\Gamma+p'=A-B\). The representative test
on \(v y>Z-p'/2=(M-A)/2\) in \eqref{calc:174e} uses precisely this
inequality and \(A+r\ge2B\), including for the two unwanted
norms of \eqref{calc:148h}. In particular when \(M=D_0\) both
\(v x_*,Y\ge X+1/8\), since \(p'\ge1/4\).

We have \(D_1\ge I\), since \(f-B+r/2\ge0\)
also at \(B=e\), where \(r=e-I/2\).
The product estimate of \eqref{calc:148d} at \(d_1/z_E\) gives
\(vT_2(x_a)\ge2X+I\). The error gains
\(p'+\Gamma=I+f-B\) and the polar gains
\(W-B=I+f-B+r/2\). Thus
\begin{equation}\label{calc:183g}
\fitmath{.86\linewidth}{vT_2(x_*)\ge M-2f+\min(0,f-B) .}
\end{equation}
The same bound holds on \(v y\ge Y\) by
\(2Y+\Gamma=M-f-B+r/2\). It exceeds \((M-B)/2\)
even at \(M=D_0,\ B=1/2\). For a scalar it exceeds
\(M/2\) unless \(h=K\), where it is at least \(M/2\)
by rounding to the half-integral orders in \(H\).
On \(Y\) the bound at that height is strict, by \(B<f\)
or \(B=e,\ r>1/2\).

At \(h=K\) we also have
\begin{equation}\label{calc:183h}
\fitmath{.86\linewidth}{v(T_2(x_*)-T_2(x_{*,0}))>M/2 .}
\end{equation}
If \(B<f\), both error bounds in \eqref{calc:183g} are already strict
above \(2X+I=M/2\). We use the digit choices for \(q,c\)
separately and add them, as in \eqref{calc:165c}. Their square and
quadratic norm approximations retain gain \(f_1\) by the
factor two and the quadratic trace gain. The change of the
approximant is the sum of
\(d_1r_c/z_E\) and \(-d_1r_q c/(z_E z_{E,0})\).
Both have orders strictly above \(X\) and retain second-minor
gain \(I\) by \eqref{calc:183f}. All polars gain \(W-B>I\).
This proves \eqref{calc:183h} in this case.

For \(B=e\), \(r>1/2\) so \(W-B>I\) still.
The same proof applies to the approximant. In \eqref{calc:127b}
subtract the two representative tests. Only the factor
with \(c T_2(y)\) remains. Now test on
\(v y>(M-A)/2-1/4\), still at least the open threshold
\(Y\) since \(r\ge1\). Indeed here \(I\ge3/2\)
and \(I\le e-3/2\). The extra \(M-t\ge1/2\)
gives the same inequalities for \(r_c y\) in \eqref{calc:148h}.
Thus the change in \(L-d_1(r_q+r_c)\) gains an additional
\(1/4\) over \(X-M+p'/2\). Division by \(z_E\) preserves
this improvement since the denominator changes relatively
by at least \(1/2\). In the pure second minor of the change
the gain is now \(p'+\Gamma+1/2=I+1/4\).
All polars are strict as before. This proves \eqref{calc:183h}.

\proofstep{6}{The coincident relative break}\hypertarget{proofstep:4588901}{} 

If \(r=f\), then \(I=1/2,\ B=e,\ A=e+1/4,\ 0\le2\ell\le f\) and \(\Gamma=\min(1/4,2\ell)\).
Here \(X=M/2-e\). Directly from \eqref{calc:127b},
\begin{equation*}
\fitmath{.987\linewidth}{v x_*\ge X+\tfrac12\min(f-2\ell,
               \Gamma-I+B-2\ell+\lambda,0) \ge X ,}
\end{equation*}
where the last entry is omitted when \(q=0\).
At \(M=D_0\) this reaches the source group after the trace:
if \(\ell>0\), then \(\ell\ge1/8\), and if \(\ell=0\)
both remaining margins are at least \(1/4\).

For \eqref{calc:183g} use \eqref{calc:178f} with \(p'=f-2\ell\) and this \(X\).
In detail \eqref{calc:127d} gains \(\Gamma+1/4\ge A-B\),
and both norm representatives apply on \(v y>(M-A)/2\)
since \(A\ge B\). All the approximating terms have order
at least \(X\) after division by \(z_E\), using
\(v d_1\ge-e\). Products from \(D,H\) gain \(I\)
and multiplication by \(r_d\) retains gain at least
\(1/4\) by \eqref{calc:127d}. The pure error gains
\(p'+\Gamma\ge1/4\) and every polar gains
\(W-B=1/4+\ell\). Thus \(vT_2(x_*)\ge2X+1/4\),
as required. On \(Y\) use \(2Y+\Gamma=M-A-\ell+\Gamma\),
strictly above \(M/2\) for \(M\ge K\).
At \(h=K\), testing the difference in \eqref{calc:127b} directly gives
\begin{equation*}
\fitmath{.987\linewidth}{v(x_*-x_{*,0})\ge X+u/2,\quad
 u=\min(f-\ell,\Gamma-I+B-2\ell+1/2,1).}
\end{equation*}
Here \(f-\ell=2(Z-Y)\), the second margin uses
\(M-t\ge1/2\), and the last allows for division by
\(z_E\). We have \(u\ge1/2\), with \(u=1\) if
\(\ell=0\). Thus \(u+\Gamma>1/2\) and
\(W-B+u/2>1/2\), proving \eqref{calc:183h} in this case too.

\proofstep{7}{Localization with the source trace and scalar norm}\hypertarget{proofstep:4590516}{} 

For all the preceding cases, \eqref{calc:148d} applies with the
three positive margins \(A-B,I,2A-B\).
We use \(v x\ge X\) on both sets of arguments. The source
trace reaches \(L_s/4\) since \(X\ge L_s/4\) if
\(M\ge K\), and the extra \(1/8\) at \(D_0\) was
checked above. On \(Y\) use \(Y+\ell\ge L_s/4\).
For the scalar, \(X+W>M/2\) by \(I>0\), and the
ground second coefficient is ordinary by the first-minor
bound and \eqref{calc:183g}. Since \(A\le2e-7/4\), substitution gives
\begin{equation*}
\fitmath{.987\linewidth}{\begin{gathered}
 2X>(M-A)/2,\quad 4X>M/2,\quad 3X+W-B>(M-B)/2,\\
 \min(4X+2W-A,4X+2W-B,5X+W,6X+W-f,8X)>M .
 \end{gathered}}
\end{equation*}
In degree six use \(\Gamma\ge W-B-f\) and
\(2(W-B)\ge W-f\), also at \(r=f\).
On \(Y\), \(3Y+W>M\) and \(4Y+B>M\), since
\(M-2A+B-2r>0\) by the three values of \(r\)
and \(2\ell\le r\). Thus the translations of \eqref{calc:148a}
give \eqref{calc:126d}, with the additional factor of \eqref{calc:165e}
at \(h=K\). This factor cancels against its zero-line
value by \eqref{calc:183g}--\eqref{calc:183h}, since both second coefficients
have order at least \(M/2\) and their difference has
strictly greater order.

\proofstep{8}{The norm and cube}\hypertarget{proofstep:4591716}{} 

For \(r<f\) the fourth norm requires gain over \(4X\) of
\(M-\lambda-B-4X=2I-B+4f-M-\lambda\le 2I-B .\)
By \eqref{calc:183f} the changes gain \(W-B,p'+\Gamma,2p'\)
in odd, second and fourth degrees, respectively, and the
norm approximation gains \(D_1\). All are strict.
For the first three the surpluses over \(2I-B\) are
\(f-I+r/2, f-I, 2(f-I)+B-2r\). The last is at least
\(\min(2(f-I),2f-I-B)>0\).
For \(D_1\) the two surpluses are
\(f-I+r/2,2(f-I)+B-r\). Thus the norm term is exactly
the one of \eqref{calc:121b}. The cube requires gain over \(3X\) of
\((I-r+4f-M)/2\le(I-r+1/4)/2<p'/2 .\)
Hence \eqref{calc:183f} permits replacing the numerator \(L^3\)
by \(d_1^3 d r_d\).

To identify the cubic use a second square approximation
\(\widehat r\) solely in the traced expression
\(S'=\Tr_{E/D}(d r_d/z_E^2)\).
When \(B\ne I\) use \eqref{calc:127d} in \(R\otimes_F H\)
with gain \(a_0=\Gamma\). When \(B=I\) use
\eqref{calc:127f} in \(D\) with gain \(a_0=I-r\).
In both cases \(f_1>a_0\) and \(a_0+r\ge I\).
Thus \(v(r_d-\widehat r)\ge(v d+a_0)/2\) by comparing
their squares, since \(v2=e\). After tracing with gain
\(\ell=r/2\) the doubled lower bound on the change of
\(S'\) is \(M+3\lambda+a_0+r\). This is strictly
above \(I+4f\) except possibly at \(h=K\).
At that height take separate approximations of \(q,c\)
and add them. For \(B<I\) approximate \(q\) in \(R/F\)
to relative square precision \(I>\Gamma\), and for
\(B=I\) in \(D/R\) to precision \(f>I-r\).
The \(c\)-part has the extra \(M-t>0\).
For \(B>I\) already \(a_0+r=B>I\).
This makes the traced error strict in every case.

For \(B=I\) the traced expression with \(\widehat r\in D\)
is itself trivial at the needed precision since the product
expansion gains \(B\) under trace, and
\(M+3\lambda+2B>I+4f\). Put \(S''=0\) in this case,
and \(S''=\Tr_{E/D}(d\widehat r/z_E^2)\)
otherwise. In \eqref{calc:125c} use precision \(I\), and compare
with the squared trace as in \eqref{calc:164c}. When \(B=I\) the
trace in \eqref{calc:125c} gains \(B\) on geometric expansion.
Otherwise the square error gains \(\Gamma+r\ge I\)
and the doubled terms gain \(e\). Hence for the ground
sum \(S_0\) at the joint norm,
\begin{equation*}
\fitmath{.987\linewidth}{2v(S_0-S'')\ge D_0+I,\qquad
        \partial(S_0-S'')\ge8e-2+i .}
\end{equation*}
Both expressions agree with elements of \(R\) through
this last grade. For \(S_0\) use the even-order calculation
after \eqref{calc:183c} and replace \(\beta^2\) by \(-N_{D/R}\beta\)
to relative order \(f\). For \(S''\) replace \(z_E^2\)
by \(-N_{D/R}\beta+d^2\) to the same precision, since
the depths are distinct. The new argument belongs to
\(R\otimes_F H\), and the error has order at least
\(M/2+f>(I+4f)/2\) before tracing.
The odd grade is therefore excluded, as required.
This gives the cubic of \eqref{calc:122h}.

If \(r=f\), both norms vanish since
\(4X+B>M,\ M+B>2A+2f\).
We use the same parity proof with \(S''=0\) since \(B>I\).
For the actual cube the margin at \(X\) is
\(3X+W-M=M/2-2e+1/4+\ell\).
For \(q=0\) this is positive unless \(\ell\le3/8\),
when the first two margins in the bound on \(x_*\)
are each at least \(3/4\). At \(h\ge4e\)
the margin is positive. Finally at \(h=K\)
compare the cubes at \(c\) and zero. The change of
\(x_*\) gains \(u/2\), and that of \(z_E\) gains
at least \(1/2\). The margin \(-1/4+\ell\)
is therefore strictly overcome, including at \(\ell=0\)
where \(u=1\). This proves \eqref{calc:183e}.

\proofstep{9}{The reducible reference and the signed differential}\hypertarget{proofstep:4595223}{} 

Write \(Y_4\) for the matched source and
\(\kappa=\omega_{H/F}\). We finish using the expression
\(N_0\) above, so \(\Gamma_0'=\Lambda_0(\chi\circ N_D)\)
is the translated auxiliary label on \(D\).
Outside \(h=K\), apply \eqref{calc:183e} and the formal identity
of \eqref{calc:108a}--\eqref{calc:109a} as at the end of \eqref{calc:164a}.
For \(b\ge4j+1\) use the common test coefficient.
Otherwise \(M+\min(A,B)>4B\) gives the test quotient
of \eqref{calc:155a}, and \eqref{calc:154a} applies. Indeed for \(k=\max(D_0,h)>2j\)
the required unit has order at least \(k-j>k/2\),
with \(4(k-j)\ge8e-1\). For \(j=2e,\ k\le4e\)
use \eqref{calc:183d} and the calculation following it at \(M=D_0\).
In the upper order \(4vV=8e+1\), and at \(h=4e\)
it is \(8e\) with ordinary scalar norm by \eqref{calc:139c}.
These are all remaining depth orders outside \(h=K\).

Now let \(h=K=4e-1\), so \(k=M=h>t\). Divide the
two signed expressions by
\(w(Y_4\chi)\,w(Y_4\chi\kappa)\)
instead of \(w(Y_4\chi)^2\). The references already match.
Choose an ordinary coefficient \(\alpha\) of \(\kappa\)
of height \(j\). We first compute the change of reference:
\begin{equation}\label{calc:183i}
\fitmath{.86\linewidth}{\frac{w(Y_4\chi\kappa)}{w(Y_4\chi)}
    =\frac{\psi_F(4\alpha)}
         {\Gamma_0'(1+\alpha/z)\,\kappa(P(-q))}.}
\end{equation}
Indeed \(q+\alpha\) is an ordinary coefficient for
\(\chi\kappa\), and at this odd height both normalized
ground scalar integrals are one. We use the two upper compact
scalar formulas at \(\gamma\), then \eqref{calc:183c} for \(q+\alpha,q\).
The two grade-one characters agree since
\((q+\alpha)/q\) is principal. The displacements
\(X_{q+\alpha},X_q\) in the two norm arguments are ordinary,
so their phases cancel the phases in \eqref{calc:183c}. The traces give
\(\psi_F(4\alpha)\). Finally
\(\kappa(P(-q-\alpha)/P(-q))=1\) by \eqref{calc:139c} at
\(v(\alpha/z)=k-j\ge2e-1\), since the trace has
order at least \(k-j+A>j\) and all higher terms are killed.
This proves \eqref{calc:183i}.

For later uses of the same reference, let the scalar
dominate with \(h>j\) of either parity. On \(v_F y\ge h/2\)
one has
\[
 \frac{\psi_F((q+\alpha)y)}{(\chi\kappa)(1+y)}
   =\frac{\psi_F(qy)}{\chi(1+y)}
\]
since \(v_Fy>j/2\). Thus the two scalar integrals agree
by midpoint localization, each with the offset of its own
character at the indicated coefficient. In the formal
identity \eqref{calc:165g} at the trivial inducing line one
uses the single embedded offset \(u_D+u_q\). The actual
identity there evaluates both integrals on the same
valuation shell by induction. It does not require \(q\)
to be an ordinary coefficient for \(\chi\kappa\).

In \eqref{calc:154a}, for \(3j\le b<4j\) retain the exact discrepancy
of the single unit. With \(V=\alpha z/(z^2+p_T z+n_T)\)
one has
\begin{equation*}
\fitmath{.987\linewidth}{\frac{\psi_D(zV)}{\Gamma_0'(1+V)}
          =\frac{\psi_F(4\alpha)}{\Gamma_0'(1+\alpha/z)} .}
\end{equation*}
Indeed \(v(V-\alpha/z)\ge k-j+\min(k-t+B,2(k-t)) \ge k-j+1\ge2e\). Thus the difference reaches \eqref{calc:183d}
and both ordinary laws. Dividing it by \(1+\alpha/z\)
has no effect on the linear phase since
\(-k+2(k-j)+1+A>0\). For \(b\ge4j+1\) one has
\(j<2e\), so the right side is already one by \eqref{calc:183d}
and the ordinary laws. Consequently \eqref{calc:183i} removes exactly
the extra discrepancy in the compact differential, as well
as the factor \(\kappa(G_P)\) for \(G_P=P(-q)\).

Explicitly, with \(U_A=1+p_T/z+n_T/z^2\) and the notation
of \eqref{calc:105c}, the normalized compact expression is
\begin{equation*}
\fitmath{.987\linewidth}{\frac{\psi_F(4p_T)R_{x_A}}
          {\Gamma_0'(U_A)\,\xi(G_P Z(c))\,\kappa(\ell_A)} .}
\end{equation*}
Here in the common-coefficient case the test correction
is the ground factor by \eqref{calc:170b} and \(R_{x_A}=1\).
For the arithmetic expression divide \eqref{calc:105e} by its value
for \(c=0,\ \xi=1\) over the same field. Induction gives
exactly the indicated reducible reference. In the ratio
of the two joint integrals \eqref{calc:183e} leaves the ratio of
formal Gaussians and the supplement \(\delta_0(U_A)\).
At zero the formal identity \eqref{calc:165g} gives
\(\lambda_{E/F}G_E=\kappa(G_P)r_0(z)^2\), since the
ground scalar Gaussian is one. Thus in the formal comparison
of \eqref{calc:108a}--\eqref{calc:109a} the source factor is
\(r_0(U_A)\delta_0(U_A)=\mu(U_A)\), and the test
factor retains just \(R_{x_A}\) and \(\kappa(\ell_A)\).
This gives precisely the displayed compact expression.
\end{proof}

\section{Strict pairs, maximal relative break and tame transport}\label{sec:end-D3}\runningguide{Part \thepart\quad\S\thesection\qquad Strict pairs, maximal relative break and tame transport}

For a strict pair we determine how the relative Swan conductor
changes at the last break. We then compare the two possible orders
of tame transport and descent.

\subsection{The last break and the relative Swan conductor}

\begin{proposition}[Tests below the last source break]\label{calcs:D3.43}
For a strict pair \(i<b'\), put \(I=i/2\), \(C=b'/4\), \(D_0=s/4\), and \(B=j/2\), where \(j\) is a least inducing break or \(b/3\) for a primitive test of core Swan \(b\). For odd \(s\), the signed comparison and all its scalar translates hold under
\begin{equation}\label{calc:184a}
\fitmath{.86\linewidth}{{\qquad D_0>\max(3e,4C+I),\qquad B\le C+I/2 .\qquad}}
\end{equation}
Consequently the whole orbit has all signed tests if
\begin{equation}\label{calc:184b}
\fitmath{.86\linewidth}{{\qquad D_0>\max(3e,\,2e+2C,\,4C+I).\qquad}}
\end{equation}
In particular this holds for every \(b'\le2e\) at odd \(s>12e\), without assuming \(I>C\).
\end{proposition}
\begin{proof}
We retain the notation of \eqref{calc:182d}, and put \(F_*=C+I/2\), \(A=I+C\). For the assertion with \(b'\le2e\), note that \(I<2C\), so \(4C+I<6C\).

As in Proposition~\ref{calcs:D3.40} it suffices to prove \eqref{calc:184a} for a ramified
induction, with the same inequalities in the tame scale for
primitive tests. By Proposition~\ref{calcs:D3.6} we need only
\begin{equation*}
\fitmath{.987\linewidth}{3B\le t=b/2<4B,\qquad M=\max(k,t)\le4B,\quad
                    k=\max(D_0,h).}
\end{equation*}
We use the scalar moves of \eqref{calc:149a} and the notation
\(z,\nu,\Gamma,Q,V\) of Proposition~\ref{calcs:D3.38}. In particular \(q=0\)
or \(M=h=k>t,D_0\). Here \(C<e\) and \(b'\) is odd.
We have \(D_0>I+3C\), so \(s-2i>3b'\) and \eqref{calc:134b}, \eqref{calc:140a}
give the same relative break on both sides. Take Proposition~\ref{calc:131}
as in \eqref{calc:182f} with \(K=\max(b',\lceil w/2\rceil)\),
\(f=K/4\). In fact \(D_0>K\) since
\(D_0-2A>2C-I=(b'-i)/2\ge1/2\). The proof of \eqref{calc:182f}
works unchanged here, including \(i=2e\); its estimates
use \(s>4K,\ w\le2K\) and the relative break, without
any strict upper bound on \(i\).

The source increment \(V\) has order \(\ge M-2B>2C\)
since \(2B\le2C+I\). Also \(M+A>4B,\ M+I>4B\) since
\(4B-I\le4C+I\). Hence the untwisted arithmetic line
is ordinary at this increment, the compact correction
is one by \eqref{calc:182f}, and any scalar pullback is ordinary by
\eqref{calc:139c}. This proves \eqref{calc:154b}. The test refinement and
scalar quotient are as in \eqref{calc:155a}, since \(A>B\) and
\(M>3B\). It remains to prove \eqref{calc:154a}.

Write \(d=c+q,\ z_E=\beta+d\). The coefficient \(d_1\)
in \eqref{calc:131f} satisfies \(v d_1\ge-F_*\) by the second-minor
gain \(I\). By \eqref{calc:125c} the squared cubic sum has order
at least \(\min(M+B,D_0+A-f)>4C+I=6F_*-2A\), using
\(A\ge f\). Thus the cubic supplement is one. By \eqref{calc:157b}
the only possible supplement at \(Q\) is
\begin{equation}\label{calc:184c}
\fitmath{.86\linewidth}{\psi_H(-N_D(d_1)d^3/P_\beta(-d)).}
\end{equation}
This is one for \(B\ge I\) since \(M+B>4C+2I=4F_*\).

\proofstep{1}{The two quadratic extensions and the residual ideal}\hypertarget{proofstep:4602693}{} 

We use \(D/R/F,\ M_0=RH,\ E=DH\), with products understood
as in \eqref{calc:148b}. Write \(r,\ell\) for the gains from \(M_0\)
to \(R\) and from \(E\) to \(D\), respectively,
\(W=A+\ell,\ T_i=e_{i,E/H}\). Let \(\gamma\) be the gain
in \(vT_2(y)\ge2v y+\gamma\). The two bounds in \eqref{calc:148b}
are \(I+r-B\) and \(2(C+\ell-r)\). Thus
\begin{equation}\label{calc:184d}
\fitmath{.86\linewidth}{\begin{aligned}
 r=B/2,\quad 2\ell=r,\quad\gamma=I-B/2
    &\qquad\text{if } B<I,\\
 0\le r\le I/2,\quad 2\ell=r,\quad\gamma=r
    &\qquad\text{if } B=I,\\
 r=B-I/2,\quad 2\ell=r,\quad\gamma=I/2
    &\qquad\text{if } B>I,\ r<C,\\
 r=B-I/2,\quad 0\le2\ell\le C,\quad\gamma=\min(I/2,2\ell)
    &\qquad\text{if } B>I,\ r=C.
\end{aligned}}
\end{equation}
Indeed \(I<2C\) and \(B\le F_*\) ensure \(r\le C\);
equality requires \(B>I\). The possible common quadratic
field is included in the case $B=I$.

Set
\begin{equation*}
\fitmath{.987\linewidth}{X=M/2-F_*,\qquad Y=(M-W)/2,\qquad
 Z=M-W-X=M/2-I/2-\ell,\qquad p_*=C-2\ell .}
\end{equation*}
Then \(M>4C+I>3F_*\), \(Y-X=(C-\ell)/2>0\), and
\(Z-p_*/2=(M-A)/2\ge Y\). The actual and formal
joint phases on \(v y\ge X\) are related by
\begin{equation}\label{calc:184e}
\fitmath{.86\linewidth}{\mathcal A(y)=\Psi(y)\,
             \psi_H(-dT_4(y))\,\psi_F(-q N_{H/F}T_2(y)).}
\end{equation}
Here are the estimates for the expansion in \eqref{calc:157d}. The
source trace reaches \eqref{calc:131e} since \(A+f\ge2F_*\) and its
cubic is killed by \(3X+A>M\), exactly \(M>4C+I\).
The test trace has order \(\ge M/2+I/2+\ell-B>B\),
and the ground trace has order \(\ge M/2+I/2+\ell\).
The field second coefficients are ordinary by
\(2X>(M-A)/2\) and \(2X+\gamma>(M-B)/2\). For the latter
use \(4F_*-M<I\) and \(B+2\gamma\ge I\) in every case.
For the ground second coefficient use the gain
\(\min(A,I+2\ell)\ge I\), so \(2X+I=M-2C>M/2\).
All products of traces with second coefficients, and all
third coefficients, are killed by \(3X+W>M\).
The fourth coefficients are ordinary since \(4X>M/2\).
The other term of the ground fourth coefficient in \eqref{calc:155a}
has order \(\ge4X+2W-B>M\), and degrees at least five
are killed by \(5X+B>M,\ 6X>M\); for the fifth one can
also use the trace-times-fourth bound \(5X+W>M\) and
the third-times-second bound in the same expansion.
This gives \eqref{calc:184e}.

On \(v y>Z\) both phases are trivial. Indeed
\(Z+\ell=M/2-I/2\), \(Z+W-B=M/2+F_*-B\);
\(2Z\ge M-A,\ 2Z+\gamma\ge M-B\), and the ground
second bound is \(2Z+I+2\ell=M\). The fourth terms
already vanish at \(v y\ge Y\), because
\(4Y+B>M,\qquad 2Y+\gamma>M/2 .\)
The first uses \(2W\le2I+3C<M+B\), since \(B+C>I\)
by \(B\ge M/4>C+I/4\) and \(I<2C\).
For the second use \(W-\gamma\le A\) when \(\gamma\ge\ell\),
and \(W-\gamma=I/2+C+\ell<2C+I/2\) otherwise.
Thus the joint integral localizes to \(v y\ge X\), and
the formal phase on \(v y>Y\) is additive. Represent it by
\(\psi_E(-L y)\); then \(x_*=L/z_E\) has order \(\ge X\).
The two coordinate changes of \eqref{calc:148a}, \eqref{calc:157a} identify the
quotient of the actual and formal integrals with the two
extra factors in \eqref{calc:184e} at \(x_*\). In detail, at an
arbitrary point of the residual ideal, translate the actual
argument multiplicatively and the formal one additively
by \(v y>Y\). Both ratios are
\(\Psi(y)\psi_E(z_E x y)\), so both integrals restrict
to \(x_*+\{v y\ge Y\}\). On that coset make the same
two changes with \(v y\ge Y\) to get the identical inner
integral. The multiplicative and additive coordinates have
the same measure since \(X>0\).

\proofstep{2}{Required centre precision}\hypertarget{proofstep:4606180}{} 

When \(B>I,\ r<C\), both extra factors are already one
throughout \(v y\ge X\): \(4X+B>M\) and
\(2X+I/2>M/2\). In the other three rows one has
\begin{equation}\label{calc:184f}
\fitmath{.86\linewidth}{v\big(L-r_d(d_1-d_H(1))-d_H(q)\big)
                         \ge X-M+p_*/2 .}
\end{equation}
Here \(d_H\) denotes the norm representative used in \eqref{calc:157f}.
For \(B<I\) or \(B>I,\ r=C\), take \(r_d\) in \(M_0\)
as in \eqref{calc:127d}. For \(B=I\) take \(r_d\) in \(D\) by the
trace-one projection in \eqref{calc:127f}, possible since \(r<C\).
The substitution \(T_2(r_d y)\) for \(dT_2(y)\) gains
at least \(A-B\) over \(2v y+v d\). Indeed for \(B<I\)
the gain in \eqref{calc:127d} is \(2I-B\), which suffices since
\(I>B>C\). For \(B>I,\ r=C\) it is at least
\(I/2=A-B\). For \(B=I\) the first bound of \eqref{calc:127g}
is \(\min(r+\min(C,I-r),2C-r)\ge C=A-B\), since
\(I=B>C\).

Test on \(v y>(M-A)/2=Z-p_*/2\). Both field traces
are ordinary there and \eqref{calc:157e} holds by the trace-square
identity. Its \(\beta\)-norm term is killed. Make the
preceding substitution and put \(x=r_d y\); then
\(v x>-A/2,\ vT_1(x)>A/2+\ell-B\ge-B/2\).
In \eqref{calc:148h} the relative norm to \(D\) is killed and
the other terms give \(d_1\) and \(-d_H(1)\).
Similarly \(vT_1(y)>(M-B)/2\) gives \(d_H(q)\).
Raw duality proves \eqref{calc:184f}. Notice that \(v d_1\ge-F_*\)
and \(F_*\ge B\), so every approximating summand after
division by \(z_E\) has order \(\ge X\).

If \(B<I\), the ground phase in \eqref{calc:184e} vanishes on the
whole residual ideal since \(2X+\gamma=M-2C-B/2>M/2\).
Both \(H\)-representatives in \eqref{calc:184f} can be omitted since
\(F_*-B>p_*/2\), using \(2C>I>B\). The gain required
in the fourth norm is
\(M-B-4X=4F_*-M-B<I-B<2p_* .\)
Indeed \(2p_*=2C-B\). The pure error gains \(2p_*\),
the mixed second term gains \(\gamma+p_*\) and both odd
terms gain at least \(W-B>I-B\). The bound on the
mixed second term uses \(\gamma=I-B/2\).
Thus \eqref{calc:184e} at the centre gives the fourth norm evaluated
at \(d_1r_d/z_E\). Since \eqref{calc:127d} gives
\(N_{E/H}r_d/d^2\) equal to one to relative precision
\(2I-B>I-B\), this is exactly the supplement \eqref{calc:184c}.

Finally suppose \(B=I\), or \(B>I,\ r=C\). The fourth
norm is one throughout the residual ideal. We have
\begin{equation}\label{calc:184g}
\fitmath{.86\linewidth}{vT_2(x_*)\ge2X+I/2>M/2 .}
\end{equation}
For the pure error in \eqref{calc:184f} use \(p_*+\gamma\ge I/2\)
in both rows. The polar gain is \(W-B\ge I/2\).
A sum of products of elements of \(D,H\), each product
of order at least \(u\), has second coefficient over \(H\)
of order at least \(2u+I\) by \eqref{calc:139c} and the trace bound
on \(D\). Thus the geometric expansion of \(1/z_E\)
gives the required bound on \(d_H(q)/z_E\) and on the
other summands when \(r_d\in D\). When \(r_d\in M_0\),
apply \eqref{calc:127d} to \(y=(d_1-d_H(1))/z_E\), such a sum with
each term of order at least \(X-v d/2\).
Both \(dT_2(y)\) and the substitution error have order
at least \(2X+I/2\). This proves \eqref{calc:184g}, killing the
last phase.

We have thus recovered exactly the actual source supplements
in all cases. We apply the formal identity \eqref{calc:108f}--\eqref{calc:109i} with
the genuine test quotient as in \eqref{calc:155a} and then the
differential of \eqref{calc:154a}. This proves \eqref{calc:184a}. The complementary
break order in \eqref{calc:184b} is \eqref{calc:182d}, with primitive tests
included by Proposition~\ref{calcs:D3.40}.
\end{proof}

\begin{proposition}[The relative Swan at three times the inducing break]\label{calcs:D3.44}
For \(e\ge2\) and \(s=16e-5\), strict-pair sources with
\[
 i=2e-1,\qquad b'\in\{4e-1,4e\}
\]
satisfy all signed tests induced from ramified quadratics and
all scalar translates. The assertion includes both induced and
primitive relative blocks at relative Swan \(3(4e-1)\).
\end{proposition}
\begin{proof}
The relative Swan conductor is \(3(4e-1)\). If the relative block
is induced, a smaller least break would give that smaller
compact break by \eqref{calc:134b}. Otherwise the inducing break is
\(4e-1\) after the tame cubic of Proposition~\ref{calcs:D1.52}, unramified by \eqref{calc:129a}
as in \eqref{calc:173a}. Thus we may assume the relative block induced
of break \(4e-1\). Indeed in the primitive case the unramified
cubic descends from the first quadratic to the ground field,
and \eqref{calc:182a}--\eqref{calc:182c} permit the genuine enhanced and test
presentations over this cubic. For the upper order use
\(w(T)^4\) as in \eqref{calc:170a}, with the source unit divided by
the test norm and test polynomial divided by \(c^4\).
The proof of \eqref{calc:182c} works unchanged there: the scaled
inverse-variable polynomial has integral reduction and
positive gap, giving the same comparison on the principal
test unit. The remaining determinant is the source
determinant at the ground test norm. Thus the two normalized
quotients are cubed and descend as in \eqref{calc:170a}. This argument
also applies when a lower scalar has first been moved to
the source, by \eqref{calc:133a}, Proposition~\ref{calcs:D2.16}.

\proofstep{1}{Polynomial change and normalized scalar lists}\hypertarget{proofstep:4611614}{} 

Over the field now under consideration retain the notation
of Proposition~\ref{calcs:D3.42}, with
\begin{equation*}
\fitmath{.987\linewidth}{\begin{gathered}
 K=4e-1,\quad i=2e-1,\quad G=4e-2,\quad H_0=6e-2,\quad
 w=8e-3,\qquad s-w=8e-2,\\
 f=e-1/4,\quad I=e-1/2,\quad A=2e-3/4,\quad D_0=4e-5/4 .
 \end{gathered}}
\end{equation*}
Here \(w\) is the arithmetic different parameter. Choose the
relative compact coefficient by \eqref{calc:149b} over \(R\), valid also
at equality \(S=3K\). Thus after undoing the normalization
in \eqref{calc:161c}, \(u_N=u,\ p_N=p+\delta\) with
\(v_Rp=v_R\delta=-6e+2\). For
\(\mathcal H=P_N-P=\sum h_m X^m\) this gives
\begin{equation}\label{calc:185b}
\fitmath{.86\linewidth}{h_0=0,\qquad
 (4v h_m+(4-m)s)_{m=1}^3\ge(8e-3,8e-2,8e-1),\qquad
       h_2\equiv N_{R/F}\delta\pmod{\pp_F^{-6e+3}} .}
\end{equation}
We use the trace ideal for the first and third coefficients.
In the second coefficient the cross trace gains \(I\)
over the order of \(N\delta\).

The scalar computation before \eqref{calc:183c} still applies, retaining
all three polynomial coefficients and the trace change.
For the grade vectors at $N=s$ and $N=4K$ used there,
\begin{equation*}
\fitmath{.987\linewidth}{(I_N,L_N,J_N,L'_N)=(6e-1,2e,4e,4e-1),\quad
                        (6e,2e,4e,4e)}
\end{equation*}
respectively. In particular \(2L=J\), \(4L'_s=s+1\),
and \(2L+L'+w-N=1\) in both cases. The other strict
bounds there persist, including the rounding of \(2L+G\)
at \(4K\). The grade-one character calculation applies
since \(G<4e,\ w>2G\) and \(2K-G\) is divisible by
four. For \(X_y=\mathcal H(-y)/P(-y)\), the increments
\(X_t\) for integral scalar heights are ordinary by \eqref{calc:185b}:
below \(D_0\) the gap is at least \(3/4\), and above,
the minimum at height \(K\) is at least \(2e>K/2\)
with at least unit growth thereafter. Thus \eqref{calc:168b} holds
without the cube on the compact label and with the extra
grade-one character of \eqref{calc:183c}.

Here \(s-4H_0+w=0\). We use \eqref{calc:167a} on the chosen list instead
of asserting an unrestricted norm character. With the arithmetic test polynomial \(Q(X)=N_{H/F}(X+d)\),
take the list at \(\gamma\) as in \eqref{calc:167a}, with
\(\operatorname{wt}J\ge2\) by \eqref{calc:163b}. The normalized
polynomial has weight at least two above its dominant
monomial, so the grade-one characters sum to zero on that
list. This remains true after dividing below by
\((X+q)^2\), or above by the test norm. In \eqref{calc:167b}
both errors have grade at least \(8e-1\), since the compact
different parameter is at least \(8e-3\), and \eqref{calc:185b}
has minimum excess \(8e-3\). These grades suffice for
the line, the formal character by the first bound of \eqref{calc:183d},
and both logarithmic derivative comparisons, by
\(-s+(8e-3)+(8e-1)=1 .\)
This includes \(N_D(d_1)X^2\), of excess at least
\(8e-2\). The cubic projection of \eqref{calc:125c} at precision
\(G\) also holds on this list, since the error of the
logarithmic derivative is deeper. Thus the scalar calculation
gives \eqref{calc:170e}, with the original list convention and no cubing.

\proofstep{2}{The two possible equalities in the joint calculation}\hypertarget{proofstep:4614788}{} 

Keep \(B=j/2,\ t=b/2,\ d=c+q,\ z_E,\ M,\lambda\) of
Proposition~\ref{calcs:D3.42}. Always \(r<f\), and for \(B>I\) necessarily
\(B=e,\ r=e/2+1/4\). Thus \(p'=f-r\ge1/2\),
\(A+r\ge2B\), and \eqref{calc:183f} and \eqref{calc:183g} hold. The proof
of \eqref{calc:183h} also applies because \(r\ge1\) at \(B=e\).
For localization at \(M=D_0\) use \(X+1/8\) on both
sets of arguments as in \eqref{calc:183f}: this is \(e/2\).
At \(M\ge K\) already \(X\ge e/2\).
The source group starts at \(e/2\). With these lower
bounds the inequalities for the expansion following \eqref{calc:183h}
are strict. At \(M=D_0\) in particular they resolve the
equality \(2X=(M-A)/2\).

On \(v y\ge Y\) the fourth term vanishes. Indeed \(2\ell=r\)
and \(M+\lambda\ge K\), so
\[
 4Y+B-M+\lambda=M-2A+B-r+\lambda
       \ge 1/2+B-r>0 .
\]
The equality \(M+\lambda=K\) used below for the fourth
norm at the centre requires either \(M=D_0,\ t=4e-3/2\)
or \(M=h=K\).
Thus the translations
and comparison of the scalar second minor in Proposition~\ref{calcs:D3.42} apply.

For the cubic, \(I-r+4f-M\le p'\) with equality only
at \(M=D_0\). The extra \(1/8\) on both arguments then
makes each change strict, and \(f_1>p'/2\) suffices for
the square. The second square approximation and parity
argument of Proposition~\ref{calcs:D3.42} still work: \(f_1>a_0,\ f>I\),
\(M/2+f>(I+4f)/2\), and \(8e-2+i\) is odd. This
compares the cube to the scalar list.

For the fourth norm, the surpluses over \(2I-B\) in
Proposition~\ref{calcs:D3.42} are all positive except possibly
\begin{equation*}
\fitmath{.987\linewidth}{2p'-(2I-B)=2f-I-B=0
                             \qquad(B=e).}
\end{equation*}
The required gain equals \(2I-B\) only at the two equalities
of \(M+\lambda=K\) just identified. The mixed terms and
the norm approximation are strict also here. At \(h=K\)
the pure fourth error gives the same phase for \(c\) and zero:
the change of \(x_*-x_a\) has the additional \(1/4\)
in the proof of \eqref{calc:183h}, and \(d\) changes relatively by at
least \(1/2\). We again use the reducible reference there.
It remains to compute precisely
\begin{equation}\label{calc:185c}
\fitmath{.86\linewidth}{\psi_H(-c N_{E/H}(x_*-x_a))\quad
   \text{for }j=2e,\quad M=D_0,\quad b=8e-3,\quad q=0 .}
\end{equation}
\proofstep{3}{Residue of the pure fourth error}\hypertarget{proofstep:4617122}{} 

Normalize the ground residue character by absolute trace as
in \eqref{calc:173a}, writing \(\phi(u)=(-1)^{\Tr_{k/\mathbf F_2}u}\).
In \eqref{calc:185c} both comparisons of quadratic breaks are strict,
so \(E\) is totally ramified. Choose compatible uniformizers
under norm from \(E\) to \(D,H,R,F\), writing \(\varpi\)
for the ground uniformizer. We use \(\tau_L,\tau_{L/J}\)
as in \eqref{calc:173g}, so \(\tau_E=\tau_D\tau_{E/D}\) and
\(\tau_D=\tau_R\tau_{D/R}\). Put
\begin{equation*}
\fitmath{.987\linewidth}{\beta_0=\overline{\pi_D^s\beta},\quad
 c_0=\overline{\pi_H^b c},\quad
 n_0=\overline{\varpi^b N_{H/F}c}=c_0^2 .}
\end{equation*}
We need two trace coefficients:
\begin{equation}\label{calc:185d}
\fitmath{.86\linewidth}{{\tau_{E/D}^4=\tau_H^2/\tau_R,\qquad
 \overline{\varpi^{6e-2}h_2}=\tau_R^2/\tau_D^4 .}}
\end{equation}
For the first, the break of \(E/D\) is
\(8\ell=4r=2e+1\). On this grade the norm \(D/F\)
induces \(u\mapsto\tau_R u^2\) in ground grade \(2e\).
Indeed only \(\Tr_{R/F}N_{D/R}\) in the second
minor contributes. The relative norm has \(R\)-grade \(2e+1\),
which after dividing by \(\varpi^{2e}\) is \(-i\).
The other term has relative trace grade at least
\((2e+1+4e-1)/2=3e\) and is killed after its norm.
The odd terms gain \(w\) and the fourth power is deeper.
Thus \(\omega_{E/D}=\kappa\circ N_{D/F}\) gives
\(\phi(\tau_{E/D}^{-2}u)=\phi(\tau_H^{-2}\tau_R u^2)\)
by the norm hyperplane calculation of \eqref{calc:173g}.
This proves the first identity. For the second,
\(\delta\) represents \(\omega_{D/R}\) in raw units on
the last grade \(K\). Its leading residue at grade
\(-K-i\) is \(\tau_{D/R}^{-2}/\tau_R\) by the same
hyperplane calculation and the raw trace coefficient on
grade \(-i\). Square this residue in \eqref{calc:185b}.

In \eqref{calc:183f} put \(D_2=L-d_1 r_d\). Test \eqref{calc:127b} at
\(v y=(M-A)/2=e-1/4>Y\). The entire substitution in
\eqref{calc:148h} is strict now because \(\lambda=1/4\),
including the two norm terms. Thus only the source
norm survives after subtraction:
\(\psi_E(D_2 y)=\psi_D(\beta N_{E/D}y).\)
The bounds on \(D_2\) and \(x_*-x_a\) in intrinsic
\(E\)-grades are \(-26e+7\) and \(6e-3\).
If \(D_{2,0}\) denotes the residue at the first of
these grades, the trace pairing gives
\begin{equation*}
\fitmath{.987\linewidth}{\tau_E D_{2,0}=\sqrt{\tau_D\beta_0} .}
\end{equation*}
Indeed the two exponents on the residue \(y_0\) at grade
\(8e-2\) are \(\tau_E D_{2,0}y_0\) and
\(\tau_D\beta_0 y_0^2\). The residue of \(x_*-x_a\)
at grade \(6e-3\) is therefore \(D_{2,0}/\beta_0\).
The exponent in \eqref{calc:185c} is
\(\tau_H c_0(D_{2,0}/\beta_0)^4\).
Square it inside the absolute trace and apply \eqref{calc:185d}.
The resulting sign is
\begin{equation}\label{calc:185e}
\fitmath{.86\linewidth}{\phi\left(\frac{\tau_R^2 n_0}
                         {\tau_H^2\tau_D^4\beta_0^4}\right).}
\end{equation}
\proofstep{4}{Cancellation by the test constant}\hypertarget{proofstep:4620094}{} 

We use \eqref{calc:170a}--\eqref{calc:170e} over the field of the calculation.
In \eqref{calc:154b} the minimum gain \(I=e-1/2\) exceeds
\(2j-k\le5/4\), also for \(e=2\), so the enhanced
ordinary law removes the compact test. For \(b\ge4j+1\)
use the common test coefficient. In either case \eqref{calc:170b}
holds since the first and third gains are at least \(B\)
and the even inverse coefficients acquire the trace gain.
At \(h=K\) divide instead by the reducible reference of
\eqref{calc:183i}. On the compact side its ratio to the previous
reference is \(\kappa(G_{P_N})\), since the increment
\(\alpha/(\gamma+q)\) is ordinary by \(I>1\).
On the arithmetic side the zero-line formal identity removes
\(\kappa(G_P)\) as in Proposition~\ref{calcs:D3.42}. Thus only the two constants
\(\ell_{P_N},\ell_P\) have to be compared there.

By \eqref{calc:185b} the polynomial increment \(X_d\) is ordinary.
For \(M=D_0\) its lower bound is \(2e-1/2>t/2\)
by the gap \(D_0-t\ge1/4\). At \(M\ge K\) the bound
is \(2e+(M-K)>M/2\). This also handles \(X_q\) when
a scalar is present. Thus the cancellation in \eqref{calc:170e}
leaves just the quadratic character of the test constant
and the possible joint sign \eqref{calc:185e}.

For clarity, if a scalar dominates, the coefficients of
the changes of the two polynomials normalized at \(q\)
in positive degree \(m\), after scaling the test to
a unit, have orders at least \(2e+m(h-t)>2e\).
Indeed in each summand of \eqref{calc:185b} first evaluate at the
height \(h\) and then expand in \(c/q\). The removed
constant at \(q\) is killed by \(\kappa\) for \(h>K\).
Above with \(q=0\), the smallest gap is \(3/4\),
and the three excesses in \eqref{calc:185b} gain respectively
three, two and one times this gap, all strictly above
\(2e\). Below with \(q=0\), \(P_N(0)=P(0)\).
Write \(\delta=D_0-t\). The cubic change gains
\(3\delta\) above \(2e-1/4\). For the linear change
the constant after reduction has order at least
\(2e-3/4+\delta+B\), strictly above \(j=2B\).
Only the degree-two change of order at least
\(2e-1/2+2\delta\) can remain. It requires
\(j=2e,\ \delta=1/4\), exactly \eqref{calc:185c}.

In this last case \(c^2=p_T c-n_T\) gives constant
\(p_T^2-n_T\) in the basis \(1,c^{-1}\).
The \(p_T^2\) part is deeper. Hence
\begin{equation*}
\fitmath{.987\linewidth}{\kappa(\ell_{P_N}/\ell_P)
   =\phi\left(\tau_H^{-2}
       \overline{\varpi^{6e-2}h_2}\,n_0/\beta_0^4\right)}
\end{equation*}
since \(P(0)\) has leading residue \(\beta_0^4\).
By \eqref{calc:185d} this equals \eqref{calc:185e}. The two signs cancel.
This completes the comparison over the inducing field.
The descent above gives the result over \(F\).
\end{proof}

\subsection{Primitive data and the maximal relative break}

\begin{proposition}[The primitive block with maximal first break]\label{calcs:D3.45}
For \(e\ge2\), \(s=16e-5\), \(i=2e\), and
\(b'\in\{4e-1,4e\}\), the relative block is primitive and
every signed test induced from a ramified quadratic agrees,
including all scalar translates and both depth orders.
\end{proposition}
\begin{proof}
Write \(s_{\rm old}=16e-5\) and \(i_{\rm old}=2e\). The relative
block has Swan conductor \(12e-5\). Any least quadratic inducing break would
be at most \(4e-5/3\), hence at most \(4e-3\), and \eqref{calc:134b}
would force \(b'\le4e-3\). Thus the relative block is primitive.
As in \eqref{calc:166a}, take the totally ramified tame cubic \(K/F\)
that gives a relative inducing line over \(R=R_0K\), where
\(R_0/F\) is the first field. We retain the notation of \eqref{calc:166a}--\eqref{calc:170a},
writing \(a=3e\ge6,\ v=v_K,\ \partial=4v\). Then
\begin{equation}\label{calc:186a}
\fitmath{.86\linewidth}{\begin{gathered}
 s=16a-15,\quad D_0=s/4,\quad i=2a,\quad l=4a-5,\quad
 w=2i+l=8a-5,\quad s-w=8a-10,\\
 I=a,\qquad f=l/4=a-5/4,\qquad A=I+f .
 \end{gathered}}
\end{equation}
We use the genuine ground compact polynomial \(P_N\) of
\(\gamma\), and the arithmetic polynomial \(P\) of a
true coefficient \(\beta\) of the line \(\theta\) on \(D/R\).
Lower scalar moves preserve the hypotheses as in \eqref{calc:170a}.

\proofstep{1}{The displacement and one vanishing digit}\hypertarget{proofstep:4624281}{} 

Write \(\mathcal H=P_N-P=\sum h_m X^m\), and
\(C=N_{D/K}d_1\) with \(d_1\) of \eqref{calc:131f}. We have
\begin{equation}\label{calc:186b}
\fitmath{.86\linewidth}{\big(\partial h_m+(4-m)s\big)_{m=0}^3
          \ge(10a-6,\ 8a-5,\ 8a-10,\ 8a-3),\qquad
                  v(h_2/C-1)\ge2 .}
\end{equation}
Indeed for the two relative polynomials \(X^2-pX+u\)
and \(X^2-p_N X+u_N\) as in \eqref{calc:166a}, in intrinsic \(R\)-grades
\begin{equation*}
\fitmath{.987\linewidth}{v_R p=-6a+5,\quad v_Rp_N\ge-6a+6,\quad
 v_R(u_N/u-1)\ge3a-3,\quad v_R(p_N-p-\delta_R)\ge-5a+4,}
\end{equation*}
where \(\delta_R\) is the raw quadratic coefficient of
\(\omega_{D/R}\), of grade \(-6a+5\).
These are the trace ideals and \eqref{calc:104b} as in \eqref{calc:166c}--\eqref{calc:166d}
at \(3l/4=3a-15/4\). For the constant term and the
degree-two trace of \(u_N-u\) use \(2(3a-3+i)=10a-6\).
The linear and cubic changes have orders at least
\(-10a+10,-2a+3\), respectively. In degree two
\(N_{R/K}p_N-N_{R/K}p\) agrees with
\(N_{R/K}\delta_R\) through relative order \(>1\),
by expanding the norm of the sum and using the trace gain \(a\).

For all \(y\in D\) the second minor \(E_2(y)\) gains
\(4a\) in quartic grades by the quadratic decomposition.
On \(\partial y\ge-2a-1\) it contributes just
\(\psi_R(N_{D/R}y)\), since the inner trace has positive
grade. Thus the argument of \eqref{calc:166e} gives
\begin{equation*}
\fitmath{.987\linewidth}{\partial d_1=-6a+5,\qquad
          N_{D/R}d_1/(-\delta_R)\in U_R^2 .}
\end{equation*}
In detail, the norm representative there agrees with \(d_1\)
up to grade \(1-w+2a+1=-6a+7\) by duality. This gains
two relative \(R\)-grades on taking its norm, by the
relative trace and pure quadratic term. The digit and
quadratic-character errors in \eqref{calc:130b}--\eqref{calc:130c} have relative
\(R\)-grade at least \(l/2>2\). Taking the outer norm
proves \eqref{calc:186b}.

Choose \(\pi_K^3\) a ground uniformizer, possible by tame
ramification, and set
\begin{equation*}
\fitmath{.987\linewidth}{\pi_D=\pi_K^{-4a+4}/\beta,\qquad
 \pi_R=N_{D/R}\pi_D,\qquad \varpi=N_{D/K}\pi_D .}
\end{equation*}
The last two elements agree with \(\pi_K^2\) times an
element of \(R_0\), and \(\pi_K\) times a ground unit,
respectively, to relative orders \(>1\) in \(v\).
This follows from the bound for \(u_N/u\) and the exponents
\(-8a+8,-16a+16\) modulo three. We claim
\begin{equation}\label{calc:186c}
\fitmath{.86\linewidth}{C/\varpi^{-6a+5}\in [k_K^\times]\,U_K^2}
\end{equation}
where brackets denote Teichm\"uller lifts. At
\(y=\pi_D^{-2a-1}[y_0]\) the character of \(E_2\)
is one. Indeed \(\Tr_{R/K}\pi_R^{-2a-1}\)
has order at least zero by the trace ideal. At order zero
we can use its approximation just obtained, whose trace
has order \(2(-2a-1)\equiv1\bmod3\) if nonzero.
Also \(\Tr_{D/K}\pi_D^{-w-1}\) has positive
order since \(-w-1\) is divisible by four,
\(\pi_D^4/\varpi\) agrees with one to relative order
at least \(a\) by \eqref{calc:139c}, and \(v4=2a\).
Writing \(d_1=\pi_D^{-6a+5}([d]+[d']\pi_D+\cdots)\),
the consecutive trace ideals at \(-w,-w+1\) now force
\(d'=0\). A unit of \(D\)-grade two above one maps into
\(U_K^2\) by \eqref{calc:139c}, giving \eqref{calc:186c}.

\proofstep{2}{Ground scalar endpoints and their transfer}\hypertarget{proofstep:4627576}{} 

Write \(h_*=4a-3\). We use \eqref{calc:168b} for all ground heights
except \(h_*\), where we use its square. The first
and second gains of \eqref{calc:131c} are \(4a,8a-5\) respectively,
as in \eqref{calc:168a}, with the polar now of gain \(w=8a-5\).
In the second gain the pure basis terms still gain \(8a\)
by the same proof, with \(\partial 2=4a\).
We use \(G=4a,\ K_0=l,\ H_0=6a-5\). At $N=s$ the grades are
\[
 (I_s,L_s,J_s,L'_s)=(6a-7,\,2a-2,\,4a-4,\,4a-5).
\]
At $N=4h_*$ they are
\[
 (I_{4h_*},L_{4h_*},J_{4h_*},L'_{4h_*})
 =(6a-5,\,2a-1,\,4a-3,\,4a-3).
\]
For $h>h_*$, add \(2(h-h_*)\) to each component of the grade vector at $4h_*$.
Both sets of grades have \(2L\ge J\), and
\(4L+w,2L+L'+w,3L+w+G,2L+2L'+G\) exceed \(N\).
The ordinary inequalities at \(I_N\) are strict, and
\(L+w,2L+G,4L>2h\) for all ground shifts, since below
\(D_0\) one has \(h\le4a-6\). Also \(4L'>4h\)
except at \(h_*\). In \eqref{calc:131d} the second-minor error
gains \(8a-5\), sufficient on grade \(2h-4a+3\), giving
\(\partial(d(t)-r_t d_1)\ge-2h-4a+3\). Thus the relative
gain is \(2a-2\), with four times this gain for the norm
by \eqref{calc:122g}--\eqref{calc:131f}. The margins of \eqref{calc:122h} are
\(N-3h-4a+3,\ 2N-6h-8a+8\). They suffice, allowing
a sign in the norm at \(h=h_*\). Also
\(X_t=\mathcal H(-t)/P(-t)\) is ordinary throughout by
\eqref{calc:186b}, adding \(m(D_0-h)\) below and
\((4-m)(h-D_0)\) above to the excess divided by four.

At \(h=h_*\), translate by grade \(J+1\) in \eqref{calc:122d},
so that the selected class is the old centre modulo
grade \(L'-1=4a-4\). The cubic is constant there since
\(2L+L'-1+w>N\). All mixed norm changes vanish, using
\(2L+2(L'-1)+4a>N\) for the second one. Thus the extra
factor is the change of the centred formal Gaussian by
\(\psi_K(-tN_D y)\) on \(\partial y\ge4a-4\).
This is additive there by the same mixed norm estimates,
trivial at \(4a-2\), and is represented by a translation
\(y_*\) of grade at least \(4a-4\) by raw duality.
Indeed the annihilator of grade \(4a-4\) for this pairing
is grade \(4a-2\), so the induced pairing is perfect.
The square of the resulting quotient is
\(\psi_D(\pm(\beta+t)y_*^2)=1\).
Indeed the translation doubled lies in grade \(4a-2\);
the term with \(\beta\) is killed by the gap three in
quartic grades, and for the other use
\(\Tr y_*^2=(\Tr y_*)^2-2E_2(y_*)\)
with the gains \(w,4a\). This proves the required squared
identity by the two-reference argument of \eqref{calc:168a}.

We use \(Q=N_{H/K}(X+d)\) with the ground arithmetic test
and scalar moves of \eqref{calc:169a}, so \(d=c+q\). The normalized
polynomial has no grade-three term, since both the quadratic
trace gain and the scaled depth gap give at least six
quartic grades on nonconstant increments. Choose a ground
list \(F_0\) at \(\gamma\) as in \eqref{calc:167a} with the shift
of height \(h_*\) only in even powers. The grade-six
term, if present, is a square of the leading grade-three
line by residue perfection. For grade nine and higher
use the remaining odd lines, ground units and \eqref{calc:107q}
with grades nine and the complement for missing grades
starting at eighteen, then \eqref{calc:107p}. All weights here have
been multiplied by three. Thus \(\operatorname{wt}J\ge6\)
in \eqref{calc:167a}. It follows that
\begin{equation}\label{calc:186d}
\fitmath{.86\linewidth}{\partial(F_0(\beta)/Q(\beta)-1),\
 \partial\big(\beta(F_0'/F_0-Q'/Q)(\beta)\big)\ge8a-4 .}
\end{equation}
For the derivative use both the minimum excess \(8a-10\)
and the scaled compact different \(2i+3b'\ge8a-3\).
This suffices for \eqref{calc:167b} at both \(\mathcal H\) and \(CX^2\),
since \(8a-4>s-w,\ -s+(8a-10)+(8a-4)=1\).
For the formal character of \eqref{calc:169a}, the odd-line exponent
bound is \(-s+n+2L_s+4a=n-8a+11\).
The upper translation uses \(L_s+4h-s\ge L_{4h}\)
even for the intermediate heights over \(K\).
The ground restriction \(\omega_{D/R}|_{K^\times}\)
kills \(U_K^{2a-2}\), so \eqref{calc:107q} gives the formal identity
at \eqref{calc:186d}, using the square scaling of \eqref{calc:169a}.
Together these prove the full transfer \eqref{calc:170e} and its
formal counterpart on the normalized list. At a dominating
\(q\) the divisor \((X+q)^2\) also uses only an allowed power.

\proofstep{3}{Joint centre and the top scalar}\hypertarget{proofstep:4631904}{} 

As in \eqref{calc:169a} let \(H/K\) be the extended quadratic test,
\(j,b,t=b/2\) the scaled break, Swan and depth, \(B=j/2\),
\(M=\max(D_0,-v d),\ \lambda=M+v d,\ E=D\otimes_K H\),
\(z_E=\beta+d\), and \(T_m=e_{m,E/H}\). We use \eqref{calc:169a}
except at \(h=h_*\), where we prove the corresponding ratio
to \(c=0,\xi=1\) over the same field, as in \eqref{calc:183e}.
In particular all computations at \(h=h_*\) below
allow the zero input. We use
\begin{equation*}
\fitmath{.86\linewidth}{\begin{gathered}
 3/2\le B\le a,\quad
 r=B/2\ (B<a),\qquad 0\le r\le a/2-3/4\ (B=a),\\
 2\ell=r,\qquad W=A+\ell,\quad \Gamma=a+r-B,\\
 X=(M-A-f)/2,\quad Y=(M-W)/2,\quad Z_*=M-W-X,\quad
 p'=f-r,\quad p=\min(p',A+f-2B) .
 \end{gathered}}
\end{equation*}
Here \(r\) is the gain from \(RH\) to \(R\); at \(B=a\)
use \eqref{calc:173e} and multiplication of breaks by three. If \(r>0\)
then \(r\ge3/4\). The second gain \(2f-r\) in \eqref{calc:127a}
is at least \(\Gamma\). If \(B<a\) then \(B\le a-3/2\)
and \(p=p'\). In both branches \(p\ge a/2-1/2\).
For $M<4a$, there are three possibilities:
$M=D_0$ with $\lambda\ge3/4$;
$M=h_*$ with $q\ne0$ and $M-t\ge3/2$;
or $M=4a-3/2$ with $t=M$.
Let \(X'=X+3/8\) at \(D_0\), otherwise \(X'=X\).
Thus \(X'\ge a/2-1/4\).

For the representative \(L\) of \eqref{calc:127b} and \(x_*=L/z_E\)
we have \(v x_*,Y\ge X'\) by the three margins
\(p',\lambda,A+f-2B\). Take \(r_d\) of \eqref{calc:127d} if \(B<a\)
and \eqref{calc:127f} if \(B=a\). For \(q\ne0\) one can use
\(r_q+r_c\). The mixed square term gains \(a\). The mixed
norm term gains \(\Gamma=a-B/2\) for \(RH/H\) if \(B<a\),
or \(f=a-5/4\) for \(D/R\) if \(B=a\), by the relative
trace. These suffice for \eqref{calc:127d} and \eqref{calc:127f}, respectively.
As in \eqref{calc:169c}, put
\begin{equation*}
\fitmath{.987\linewidth}{x_a=d_1r_d/z_E,\qquad
 x_b=(r_d(d_1-d_H(1))+d_H(q))/z_E .}
\end{equation*}
Then
\begin{equation}\label{calc:186f}
\fitmath{.86\linewidth}{v(x_*-x_b)\ge X+p'/2,\qquad
       v(x_*-x_a)\ge X+p/2 .}
\end{equation}
Indeed test on \(v y>Z_*-p'/2=(M-A)/2\). The first phase
of \eqref{calc:127b} vanishes. The second-minor replacement gains
\(2\Gamma\ge A-B\) at \(B<a\) and
\(\min(r+\min(f,a-r),2f-r)\ge f=A-B\) at \(B=a\).
The identity \eqref{calc:148h} therefore gives precisely the first
line of \eqref{calc:169c}, since the relative norm is killed and
\(v T_1(r_d y)>-B/2,\ v T_1(y)>(M-B)/2\).
The two retained representatives have the additional
order \((A+f-2B)/2\) above \(X\) after division.
This proves \eqref{calc:186f}.

For the first test trace use \eqref{calc:148d}, whose margins
are \(A-B,a,2A-B>0\). Product sums from \(D,H\) have
second-minor gain \(a\) by \eqref{calc:139c} and their trace polar.
At \(B<a\) the same gain is retained on multiplication by
\(r_d\), using \(2\Gamma\ge a\) in \eqref{calc:127d}. At \(B=a\)
one has \(r_d\in D\). Thus \(x_b\) has this gain above
\(2X\). The pure error in \eqref{calc:186f} gains
\(p'+\Gamma=A-B\) and the polar gains \(W-B\).
It follows that
\begin{equation}\label{calc:186g}
\fitmath{.86\linewidth}{vT_2(x_*)\ge2X+
      \begin{cases}a&B<a,\\ f&B=a .\end{cases}}
\end{equation}
On \(v y\ge Y\) use \(2Y+\Gamma=M-f-B+r/2\).
These put \(T_2\) above \((M-B)/2\), also at \(D_0\)
where \(B\ge3/2\). For a scalar the bound exceeds \(M/2\)
except possibly when \(B=a,\ h=h_*\).

At this exceptional scalar and indeed for every \(B\) there,
write \(L=L_0+L_c\) with \(L_0\) the zero-input representative.
One can choose
\begin{equation}\label{calc:186h}
\fitmath{.86\linewidth}{v\big(L_c-r_c(d_1-d_H(1))\big)
                       \ge X-M+p'/2+1/4 .}
\end{equation}
Test the difference of \eqref{calc:127b} on
\(v y>(M-A)/2-1/4\). The phase \(\psi_H(-cT_2(y))\)
is additive even if this threshold is below \(Y\), by
the polar gain \(W-B\) and \(M-t\ge3/2\). Repeat the
preceding second-minor substitution for this phase alone.
The extra \(M-t\) pays the loss \(1/2\) in the quadratic
estimates, so the relative norm vanishes and the trace
bounds needed for \(d_1,d_H(1)\) still hold.
For \(B=a\) this gives
\(v(T_2(x_*)-T_2(x_{*,0}))>M/2 .\)
Indeed the product terms of \(x_b\) change by constituent
orders at least \(X+3/4\), using the geometric expansion
of \(1/z_E\). The pure error on the change gains
\(p'+1/2+\Gamma=f+1/2\) above \(2X\).
All polars with a changed term gain \(W-B+3/4\).
These are strict since \(M/2-2X=f+1/4\).

\proofstep{4}{Localization and the one unramified residual lattice}\hypertarget{proofstep:4636426}{} 

The estimates for \eqref{calc:126c} in \eqref{calc:169a} now hold with \(X'\).
The trace to \(D\) reaches grade \(2a-2\), and
\begin{equation*}
\fitmath{.987\linewidth}{\begin{gathered}
 2X'>(M-A)/2,\quad 3X'+W-B>(M-B)/2,\quad 4X'>M/2,\\
 \min(4X'+2W-A,4X'+2W-B,5X'+W,6X'+W-f,8X')>M .
 \end{gathered}}
\end{equation*}
These follow at \(M=h_*\) by \(X'=a/2-1/4,\ a\ge6\).
At \(D_0\) the same lower bound for \(X'\) holds with
smaller \(M\), and for greater \(M\) the margins increase.
In degree six use \(\Gamma\ge W-B-f,\ 2(W-B)\ge W-f\).
The ground second minor is ordinary by \eqref{calc:186g} and \eqref{calc:148d}.
On \(Y\) use \(3Y+W>M,\ 4Y+B+\lambda>M\), since the
last margin is \(M-2A+B-r+\lambda\ge1/4\).
Thus the translations in \eqref{calc:148a} give \eqref{calc:169e} with the
additional term \(\psi_K(-qN_H T_2(x_*))\) of \eqref{calc:165e}
when \(h=h_*,B=a\). For \(r>0\) this term occurs only
at the centre by \(2Y+\Gamma>M/2\), and cancels with
its zero-input value by \eqref{calc:186g}--\eqref{calc:186h}. Here its norm
variation uses the polar gain \(B\) and \(v T_2(x_*)\ge 2a-7/4\).

For clarity when \(h=h_*,B=a,r=0\), \(E/D\) is split
or unramified and the orders in \(E\) are multiples of
\(1/4\). Here \(Y=a-7/8\).
On \(v y\ge a-1/2\) the extra phase vanishes and the
actual and formal translations agree, so use this deeper
ideal for localization. The selected class is \(x_*\)
modulo \(v y\ge a-1\), by the pairing at \(z_E\).
On that larger residual ideal the expansion \eqref{calc:126c} with
the last term of \eqref{calc:165e} still applies, by the displayed
bounds since \(a-1\ge X'\), \(v T_2(y)\ge2a-2>(M-B)/2\),
and the trace estimate \(v T_1(y)\ge a-1+W-B>(M-B)/2\).
The cubic and fourth norm are trivial there since
\(3(a-1)+W>M,\ 4(a-1)+B>M\).
In the coordinates \((1+x_*)(1+y)\) of \eqref{calc:148a}, the extra
phase at the centre is multiplied by
\(\psi_K(-qN_H T_2(y))\). Indeed the polar of \(T_2\)
between centre and change has order
\(\ge X'+a-1+W-B>M/2\), terms at \(x_*y\)
satisfy the same strict bound, and the norm polar gains
\(B\) above twice \(2a-2\). For the centred Gaussian
on this ideal the two changes cancel pointwise. Their product is
\begin{equation*}
\fitmath{.987\linewidth}{\frac{\Psi_c(y)}{\Psi_0(y)}\,
      \psi_E((L-L_0)y).}
\end{equation*}
The test trace is ordinary by
\(vT_1(y)\ge2a-9/4>(t-B)/2\). The half-trace identity thus
gives \(\Psi_c(y)/\Psi_0(y)=\psi_H(-cT_2(y))\).
This equals \(\psi_E(-L_c y)\) throughout the residual ideal
by the extension of the representative in \eqref{calc:186h}, since
\(v y\ge a-1\) is exactly \(v y>a-9/8=(M-A)/2-1/4\)
on this value group. Consequently the quotient of the
centred Gaussian with and without the extra norm phase
is the same for both inputs. This proves the required
cancellation also here.

\proofstep{5}{The two supplements and the pure fourth term}\hypertarget{proofstep:4639304}{} 

For the cube the required gain above \(3X\) is
\((A+3f-r-M)/2\le p'/2\)
with equality only at \(D_0\), where both arguments have
the extra \(3/8\) over \(X\). Thus \eqref{calc:186f} permits
substitution of \(x_b\). At \(B=a\) all its terms are
products from \(D,H\) and \(3X+A+B-M=(M-3a+5)/2>0\),
so the cube vanishes in the character. At \(B<a\) one
can use \(x_a\) directly, and \eqref{calc:127d} permits replacing
\(r_d^2\) by \(d\), since \(\Gamma>p'/2\).
This gives exactly the ground cubic sum. Indeed \eqref{calc:186d}
suffices for the projection in \eqref{calc:125c} to order \(a\)
since the digit gain is \(4a\). In squaring the substituted
trace use \(\Gamma+r=a\) as in \eqref{calc:169a}. At \(B=a\) the
traced target instead gains \(B=a\) by geometric expansion.
All doubled terms gain \(a\), and
\(D_0+a>A+3f\), proving the cubic assertion.

For the fourth norm the gain needed over \(4X\) is
\begin{equation*}
\fitmath{.86\linewidth}{D_*=M-\lambda-B-4X=6a-5-M-\lambda-B\le 2a-2-B.}
\end{equation*}
Only at \(h=h_*\) or \(M=D_0,\ t=4a-9/2\)
can \(D_*\ge2a-5/2-B\), by the spacing of ground depths.
For \(B=a\) substitute \(x_b\). The three gains
\(W-B,p'+\Gamma,2p'\) are all strictly sufficient.
The further relative change from \(x_a\) to \(x_b\)
is a sum of products from \(D,H\) of constituent orders
\(\ge(a-5/2)/2\) by \eqref{calc:157f}. Its odd norm terms gain
\(W-B\), the second gains \(a\), and the pure fourth
term gains \(2a-5>a-2\). The norm approximation
in \eqref{calc:127f} has relative precision at least
\(\min(f,a,2(a-r))=f\) as in \eqref{calc:173a}.
Thus at \(B=a\) the answer is the substituted norm
\(\psi_H(-Cd^3/P(-d))\).

For \(B<a\) the norm approximation \eqref{calc:127d} gains \(2a-B\).
In the change to \(x_a\) the odd and second terms have
gains \(W-B,p'+\Gamma\), again strict. The only remaining
possibility is the pure fourth term
\(\psi_H(-d N_{E/H}(x_*-x_a)),\)
whose gain \(2p'=2a-5/2-B\) misses by \(1/2\) in
the two indicated cases. At \(h=h_*\) its value is
identical with the zero input. Indeed \eqref{calc:186h} and
\(M-t\ge3/2\) put the change of \(x_*-x_a\) at order
at least \(X+p'/2+1/4\). The change of the norm thus
gains an additional \(\min(W-B+1/4,\Gamma+1/2,1)>1/2\),
and the change of the multiplier gains \(M-t\).

Now take \(M=D_0,\ t=4a-9/2,\ B<a\).
We use \(L_\beta\) of \eqref{calc:130b} representing the first phase
of \eqref{calc:127b}, so
\begin{equation*}
\fitmath{.987\linewidth}{v(L_\beta/\beta)=(M-A-r)/2=X+p'/2,\qquad
 v(x_*-x_a-L_\beta/\beta)\ge X+p'/2+3/16 .}
\end{equation*}
For the second assertion test \eqref{calc:127b} at
\(v y>(M-A)/2-3/16\ge Y\), since \(\ell=B/4\ge3/8\).
Keep the source phase. The replacement \eqref{calc:127d} gains
\(2\Gamma=2a-B>A-B\), and
\(v(r_c y)>-A/2+3/16\). Its trace to \(D\) reaches
the \(d_1\) domain. In \eqref{calc:148h} the two unwanted norms
vanish by this strict bound and \(A+r>2B\).
This gives the assertion by duality, using also the
\(3/4\) gained on replacing \(z_E\) by \(\beta\)
in the error term. The additional gain on the pure fourth
term is now at least \(4(3/16)>1/2\), the other degrees
having strictly greater than \(1/2\) as well.
It remains to prove
\begin{equation}\label{calc:186j}
\fitmath{.86\linewidth}{\psi_H(c N_{E/H}(L_\beta/\beta))=1 .}
\end{equation}
Here \(E/D\) is totally ramified of break \(j\), an odd
multiple of three. Let \(a'\) be its raw quadratic
coefficient from \eqref{calc:130c}, of quartic grade \(-w-j\).
It has no next digit in \(\pi_D\). Indeed evaluate
\(\omega_{E/D}=\kappa\circ N_{D/K}\) at
\(1+\pi_D^{j-1}[u]\), with \(\kappa=\omega_{H/K}\).
The character is ordinary since \(j-1>j/2\).
Only the fourth norm can contribute on the right,
by \eqref{calc:139c}, \(j\le2a-3\). But
\(\kappa(1+\varpi^{j-1}[u]^4)=1\).
The increment agrees modulo orders \(>j\) with a
ground multiple of \(\pi_K^{j-1}\) by the choice of
\(\varpi\). Its tame trace is zero and the higher terms
have orders \(>j\). Thus the raw phase is trivial.
As for \eqref{calc:186c}, the trace of \(\pi_D^{-w-1}\) vanishes
modulo the maximal ideal and the next trace pairing is
nondegenerate. Consequently
\(N_{D/K}a'/\varpi^{-w-j}\in[k_K^\times]U_K^2\).

Put \(b_*=N_{E/H}(L_\beta/\beta)\). The relative error satisfies
\begin{equation*}
\fitmath{.987\linewidth}{v\!\left(\frac{b_*^2 N_{D/K}\beta}{N_{D/K}a'}-1\right)>1.}
\end{equation*}
Indeed the square formula of \eqref{calc:130b} has relative precision
\(\ell\) before applying \(N_{E/H}\), which improves this
to at least \(\min(W-B+\ell,\Gamma+2\ell,4\ell)>1\).
Also \(N_{D/K}\beta\) agrees with the ground constant
term to relative order \(>1\). Hence \(b_*^2\) agrees
to relative order \(>1\) with a ground unit times
\(\pi_K^{m_*}\), where \(m_*=s-w-j=8a-10-j\).
Choose \(\pi_H=\pi_{H_{\rm old}}/\pi_K\), of intrinsic
\(H\)-grade one. Its square agrees with its norm up to
sign to relative order \(B\ge3/2\); that norm is
\(\pi_K\) times a ground unit. Ground units agree with
their Teichm\"uller lifts to relative order at least three.
Comparison of squares therefore gives
\(b_*=\pi_H^{m_*}[v_0](1+\text{error of order }>1/2).\)
The error is killed since \(v(cb_*)=-B-1/2\). The leading
term multiplied by the ground test coefficient \(c\)
has zero trace to \(H_{\rm old}\) because \(3\nmid m_*\).
This proves \eqref{calc:186j}. Thus the norm in every required ratio
is the one on the ground list by \eqref{calc:186d}, \eqref{calc:167c}.

\proofstep{6}{Test displacement and references}\hypertarget{proofstep:4644804}{} 

Remove the compact test over \(F\) first as in \eqref{calc:170a}.
For \(3j_{\rm old}\le b_{\rm old}<4j_{\rm old}\) use \eqref{calc:154a}
in either depth order. The enhanced bound holds since
\(H_*\le5/4<e\) in \eqref{calc:154b}. For \(b_{\rm old}>4j_{\rm old}\)
use the common coefficient. Both reciprocal shifts satisfy
\eqref{calc:170b} since \(A>B\) and the compact trace gain is at least
\(A\). Thus the two test reference calculations of
\eqref{calc:170c}--\eqref{calc:170d} apply. We verify the remaining factors explicitly.

For \(X_d=\mathcal H(-d)/P(-d)\), the four order bounds
in \eqref{calc:186b} are divided by four and increased by \(m\lambda\)
in degree \(m\) below \(D_0\), or \((4-m)(M-D_0)\) above.
At the nearest lower test \(t=4a-9/2\) these give at
least \(2a-1\), with only degree two at that bound.
At \(h=h_*\) the minimum is again \(2a-1\).
At the upper test \(t=4a-3/2\) all orders exceed
\(2a\), and increase by at least the subsequent increase
of \(t\). At every other height the bounds exceed \(2a\)
as well, with the same growth at higher scalar heights.
Thus \(X_d\) is ordinary for \(\xi\), and at a dominating
scalar both \(X_d,X_q\) have order \(>h/2\), so that
the scalar pullback in \eqref{calc:170e} is evaluated by its linear
trace, including the quotient at \(q\).
In particular the test change is \(\psi_H(cX_d)\).

For the test quadratic character on the constant projection,
outside the two nearest cases all changes are killed by
the strict order \(>2a\) and integral reduction in the
scaled quadratic basis. At the nearest lower test the
only term of relative order \(\le2a\) in the constant
projection comes from \(-h_2 n/P(0)\), with
\(n=N_{H/K}c\). Indeed the linear term, of relative order
at least \(2a-1/2\), gains \(B\) on constant projection.
The old normalized polynomial differs from one by order
\(>1\) by \eqref{calc:139c}, so division does not affect the claim.
The quadratic character is still trivial, since when
\(j=2a\) the term of order \(2a-1\) has no next digit
by \eqref{calc:186b}--\eqref{calc:186c}, the ground approximation to \(P(0)\)
and \(n\in F\). We apply the same tame norm argument used
in \eqref{calc:186j}. For \(j<2a\) use \(j\le2a-3\).

At \(h=h_*\) divide by the reducible reference
\(w(Y\chi)w(Y\chi\kappa_{\rm old})\), with \(Y\) the
quartic and \(\kappa_{\rm old}\) the ground test
quadratic character. The compact change from the square
reference is just \(\kappa_{\rm old}(P_N(-q))^{-1}\)
for the second standard factor relative to the first.
Indeed in ground orders an ordinary coefficient \(\alpha\)
of \(\kappa_{\rm old}\) gives an increment
\(\alpha/(\gamma+q)\) of order \(\ge2e-1\), in the enhanced
ordinary law and the scalar pullback by \eqref{calc:139c}, since
\(2(2e-1)+e>4e-1\). Its norm increment is killed by
\(\kappa_{\rm old}\). Thus the additive endpoints in
the compact scalar quotient cancel. Accordingly in \eqref{calc:170c}
the quadratic character retains only \(\ell_{P_N}\).
In \eqref{calc:170d} the same holds for \(\ell_P\) by division
by the zero-line value as in \eqref{calc:183i}, \eqref{calc:165g}. The formal
source factors and supplements occur on the list divided
by \((X+q)^2\), exactly the normalized list of \eqref{calc:170e}.
The ratio \(\ell_{P_N}/\ell_P\) is killed since after
division by the constant at \(q\) every changed term
has order at least \(2a-1+(h_*-t)>2a\). This follows
by expansion in \(c/q\) of the two polynomials with
their own constant references.

Now the two ratios of joint integrals just proved supply
the arithmetic expression as in \eqref{calc:170d}, with the indicated
reference at \(h_*\). The displacement transfer \eqref{calc:170e}
cancels \(\psi_H(cX_d)\) and the upper trace change
exactly as in \eqref{calc:170a}. The matching scalar references and
odd-power descent of Proposition~\ref{calcs:D3.25} give the full signed ground
comparison in both depth orders.
\end{proof}

\begin{proposition}[Strict pairs above the relative scalar cutoff]\label{calcs:D3.46}
For an odd minimum Swan \(s\) and a strict pair \(i<b'\)
of Proposition~\ref{calcs:D2.16}, the full signed comparison holds whenever
\begin{equation}\label{calc:187a}
\fitmath{.86\linewidth}{D_0=s/4>\max(3e,2e+b'/2).}
\end{equation}
The assertion includes primitive tests and all scalar translates.
\end{proposition}
\begin{proof}
By \eqref{calc:184b} and the result above \(16e\) we need only
\begin{equation*}
\fitmath{.987\linewidth}{D_0\le \min(4e,4C+I),\qquad C=b'/4<e,\quad I=i/2\le e,
 \qquad A=I+C,\qquad F_*=C+I/2>e .}
\end{equation*}
In particular \(b'\) and \(w=2i+b'\) are odd, \(I<2C\),
\(D_0>I+3C\) and \(2C+I>2e\).
We use the same first quadratic \(R/F\) and relative arithmetic
inducing field \(D/R\) as in \eqref{calc:184a}; the relative Swan exceeds
\(3b'\). The proof works for least-break ramified inductions,
and applies over the tame cubic by Proposition~\ref{calcs:D3.40}, since the inequalities
in \eqref{calc:187a} are homogeneous. All orders in a field tower use
the current ground normalization.

\proofstep{1}{The boundary source grade \(s=2w+1\)}\hypertarget{proofstep:4650130}{} 

Take \(K=\max(b',\lceil w/2\rceil),\ f=K/4\) and Proposition~\ref{calc:131},
with the sharper kernel \eqref{calc:182f}, unless \(D_0\le K\).
Indeed \(D_0>4C\), and \(D_0>2e+2C\) leaves just
\begin{equation}\label{calc:187b}
\fitmath{.86\linewidth}{i=2e,\quad l=b'\text{ odd},\quad w=4e+l,\qquad
               s=8e+2l+1=2w+1 .}
\end{equation}
This grade is compatible with oddness. We give the forward
calculation at \eqref{calc:187b}; here put \(K=l,\ f=C,\ G=4e,\ H_0=2e+l\).
We have \(S=s-2i=4e+2l+1\) and
\(D_*=\min(S-2l,\,2\lfloor S/4\rfloor+2)=4e+1>2i .\)
Thus the argument of \eqref{calc:178b} with \eqref{calc:134b}--\eqref{calc:134c} permits the
true arithmetic coefficient on the compact side: the absolute
weight has excess at least \(D_*+2i=8e+1>(s+1)/2\).

In \eqref{calc:131c} and \eqref{calc:131d} retain the gain \(G\) on the second
minor and use \(w\) instead of \(2G\) in the substitution
for the second minor. The basis estimates of \eqref{calc:178b} only
need \(w\ge G\): in replacing \(a^4\) by its ground
approximation the two gains are \(G+w,2G\) before mixed
basis terms, and those mixed polars have gain \(w\).
The first line of \eqref{calc:131d} is unchanged by the norm identity.
The grades of \eqref{calc:131e}, \eqref{calc:122a} are now
\begin{equation}\label{calc:187c}
\fitmath{.86\linewidth}{(I_N,L_N,J_N,L'_N)=
 \begin{cases}
 (2e+l+1,\,2e+1,\,2e+(l+3)/2,\,2e+(l+1)/2),&N=s,\\
 (2h-2e+1,\,2h-2e-l,\,2h-2e-(l-1)/2,\,2h-2e-(l-1)/2),&N=4h>s.
 \end{cases}}
\end{equation}
The range $4h>s$ starts at \(h=2e+(l+1)/2\).
As \(l\le4e-1\), these give \(2L\ge J,\ 4L>N/2,\ 2L+G>N/2,\ L+w>N/2\) and
\(\min(4L+w,2L+L'+w,3L+w+G,2L+2L'+G,4L')>N .\)
The ordinary bounds at \(I_N\) are strict. This gives the
stationary calculation through \eqref{calc:131f}. On \(J_{4h}\) use
\(-4h+2J_{4h}+w=1\); thus raw duality gives
\begin{equation*}
\fitmath{.987\linewidth}{v_D(d(t)-r_t d_1)\ge-2h-H_0+\alpha_0,\qquad
                        \alpha_0=(l+1)/2 .}
\end{equation*}
The four norm changes have gain at least \(4\alpha_0\)
since \(G\ge2\alpha_0,\ w\ge3\alpha_0\).
In \eqref{calc:122h} the margins
\(N-3h-2e-(l-1)/2\) and
\(2N-6h-2e-(3l-1)/2\) are both positive for
\(N=\max(s,4h)\). Thus both supplements have exactly
their original forms.

Projection in \eqref{calc:122i} at \(G\) gives
\((s+G)/2-3H_0+w=4e-l+1/2>0\).
The norm character at grade \(v_0>2l\) is trivial by
\(s-4H_0+\min(v_0,w)>0\). The upper translation in \eqref{calc:118c}
uses \(L_s+4h-s\ge L_{4h}\). The odd-increment exponent
at grade \(v_0\), also for a change of that grade, is
at least \(-s+v_0+2L_s+G=v_0-2l+1\).
Together with the ground restriction as in \eqref{calc:182f} this
gives the character and the same kernel \eqref{calc:182f} by \eqref{calc:107q}.
It is trivial on the compact ordinary grade \(w+1\).
The constructed compact label has the scalar comparisons
and central character, so compact separation identifies
it with the label in Proposition~\ref{calcs:D2.16} as in \eqref{calc:178c}. This uses only
the forward construction at the actual coefficient.

\proofstep{2}{The formal centre for the ramified test}\hypertarget{proofstep:4653279}{} 

We retain the notation of \eqref{calc:184a}, retaining \(F_*=C+I/2\)
independently of the parameter \(f\) in the source
prescription. Outside \eqref{calc:187b} we can use Proposition~\ref{calcs:D3.6}, leaving
\(3j\le b<4j,\ M\le4B\). At \eqref{calc:187b} include all \(b\ge3j\),
without the restriction on \(M\). In both cases \(B\le e<F_*\).
For the test we have \(B>C\) outside \eqref{calc:187b}, since
\(4B\ge D_0>4C\). At \eqref{calc:187b} we have \(I=e\), so
\(B\le I\); if \(B=I\), again \(B>C\).

In \eqref{calc:184d} always \(r<C,\ 2\ell=r,\ \gamma=I+r-B\).
In fact \(B>I\) gives \(r=B-I/2<C\) since \(F_*>e\).
We use \(X,Y,Z,p_*\) of \eqref{calc:184a} and write
\begin{equation}\label{calc:187d}
\fitmath{.86\linewidth}{u=4C+I-M,\qquad
       u<\min(C,I,2C-I),\qquad p_*=C-r>0 .}
\end{equation}
These inequalities follow from \(M\ge D_0>2e+2C\).
The extra phases are needed only at the centre, so we
work first with the formal Gaussian \(\Psi\). It is
additive at \(v y>Y\) and there has exactly the three
terms of \eqref{calc:157e}. All three input traces are ordinary on
that ideal since \(W\ge A>B\), as in \eqref{calc:148a}. At \(v y>Z\)
it is one: the three second-coefficient bounds used in
\eqref{calc:184a} hold, with \(2Z+\gamma=M-B\). Take the representative
\(\psi_E(-Ly)\) on \(v y>Y\), and \(x_*=L/z_E\), so
\(v x_*\ge X\). We have \eqref{calc:184f} with the same \(p_*\).
For \(B\le I\) this was proved there, using \(I>C\) in
these rows; that inequality holds here too. For \(B>I\)
use \eqref{calc:127d} with gain \(2\gamma=I>A-B\), since \(B>C\).
Exactly the same test on \(v y>(M-A)/2\) proves \eqref{calc:184f}.

We need the two strict bounds
\begin{equation}\label{calc:187e}
\fitmath{.86\linewidth}{v T_1(x_*)>(M-B)/2,\qquad
                   v T_2(x_*)>M/2 .}
\end{equation}
For the first use \eqref{calc:148d}, testing the closed ideal by
\(y=a/z_E,\ a\in H,\ v a\ge-(M+B)/2\). Each term of \eqref{calc:157e}
vanishes by the three margins \(A-B,I,2A-B\), using the
product expansion of \(1/z_E\).
For the second, the gain required beyond \(2X\) is
\((I+u)/2\). It is strictly smaller than \(I\) and than
\(p_*+\gamma=A-B>(I+u)/2\)
by \(M>2B+2C\). This handles the pure error of \eqref{calc:184f},
and all polar terms gain \(W-B\ge A-B\).
Products from \(D,H\) and their sums with the same order
bound gain \(I\) as in \eqref{calc:184g}. For \(r_d\in M_0\) the
substitution in \eqref{calc:127d} gains \(2\gamma\ge I\).
This proves \eqref{calc:187e}. The same two bounds hold at \(v y\ge Y\)
by \(W>B\) and \(2W-2\gamma=2C+2B-r<M\).

\proofstep{3}{Actual localization and the two supplements}\hypertarget{proofstep:4655878}{} 

We verify the expansion on the two sets in \eqref{calc:187e}, as in
\eqref{calc:148a}. The source trace reaches \eqref{calc:131e} or \eqref{calc:187c} by
\(X+\ell\ge(D_0-A-f)/2\) since \(f\ge C\).
The ground trace and second coefficient are ordinary;
the second has gain at least \(W-C\), by
\(\gamma\ge W-B-C,\ 2(W-B)\ge W-C\).
We use \(2X+W-C>M/2\). In the estimates for \eqref{calc:148a} we
use the following inequalities with \(C\) in the indicated
minor bounds:
\begin{equation*}
\fitmath{.987\linewidth}{\begin{gathered}
 2X>(M-A)/2,\quad 3X+W-B>(M-B)/2,\quad
                 3X+W>M/2,\quad 4X>M/2,\\
 4X+2W-A>M,\quad 4X+2W-B>M,\quad 5X+W>M,\\
               8X>M,\qquad 6X+W-C>M .
 \end{gathered}}
\end{equation*}
Indeed \(M>3C+I\) gives the first and both mixed fourth
bounds and the last bound. For the fifth and eighth use
\(3M>6e+6C>\max(8C+3I,8C+4I)\); the other estimates
follow from \(M>2e+2C,\ I,B\le e\).
In particular the source norm is ordinary and the sixth
ground coefficient is killed by the same expansion as in
\eqref{calc:148a}. The source trace cubic is included via \eqref{calc:122c}.
Both test trace and second coefficient are ordinary
by \eqref{calc:187e}, and the scalar norm of \(T_2\) is killed.
Hence on both sets the integrand divided by its
Gaussian is exactly
\begin{equation}\label{calc:187f}
\fitmath{.86\linewidth}{\psi_E(-z_E y^3/3)\,\psi_H(-dT_4(y)).}
\end{equation}
On \(v y\ge Y\) these phases are one by \(3Y+W>M\)
and \(4Y+B>M\), the latter since \(2W=2A+r<M+B\).
The ordinary group \(v y>Z\) gives the correct conductor
as \(M-W-Z=X>0\). The multiplicative and additive changes
in \eqref{calc:148a} or \eqref{calc:184a} therefore give \eqref{calc:187f} at \(x_*\) as
the quotient of the normalized integrals.

Let \(p_0=\min(p_*,2(F_*-B))\). Dropping the two
\(H\)-representatives in \eqref{calc:184f} gives
\(v(x_*-d_1r_d/z_E)\ge X+p_0/2 .\)
For \(B\ne I\) we have \(p_0=p_*\), and for \(B=I\)
we have \(p_0=\min(C-r,2C-I)\).
The fourth term needs gain \(4F_*-M-B=I-B+u\) over
order \(4X\). Each of
\(W-B,\qquad \gamma+p_0,\qquad 2p_0\)
is strictly larger. Indeed the first two use \(C>u\)
and \(2C-I>u\); for \(2p_*\) the excess is
\(2C-I-u\) if \(B<I\), \(2C-B-u>0\) if \(B>I\),
and at least \(2C-I-u\) if \(B=I\), by
\(M>2e+2C\). These control the odd, second and fourth
changes as in \eqref{calc:184a}. For \(B\ne I\) the norm of \(r_d\)
agrees with \(d^2\) to relative order \(2\gamma>I-B+u\).
For \(B=I\) use relative precision \(\min(C,I,2(I-r))>u\)
from the proof of \eqref{calc:127f}. Hence the fourth term gives
exactly \eqref{calc:184c}.

For the cubic the required gain beyond \(3X\) is
\((u-r)/2\). We have \(p_0>u-r\) by \eqref{calc:187d}, and
\(r_d^2\) approximates \(d\) to relative order at least
\(I/2\) by \eqref{calc:127d}, \eqref{calc:127f}. Thus the cubic is
\(\psi_E(-d_1^3d\,r_d/(3z_E^2))\).
For \(B=I\) this is one since \(r_d\in D\) and the
geometric expansion gives trace gain \(B>u\).
The prescribed cubic is one as well by \eqref{calc:125c}, since
\(M+B>4C+I,\qquad D_0+A-f>4C+I .\)
The latter uses \(D_0>3C+f\) since \(f\le e\).
For \(B\ne I\) the shifted term in the squared trace
comparison of \eqref{calc:125c} gains \(\gamma+r\ge I\), exactly
as at the end of \eqref{calc:148a}. Here \(I\ge A-f\), and
\(v2=e\ge I\). Thus the trace of \(d r_d/z_E^2\)
agrees with the projected sum of \eqref{calc:125c} through error
of order at least \((D_0+A-f)/2>(4C+I)/2\).
Since \(v d_1\ge-F_*\), this gives precisely the prescribed
cubic. The argument uses \(G=4e\) in \eqref{calc:187b}, valid by
the projection check following \eqref{calc:187c}.

Both supplements have now been identified. For \(b\ge4j+1\)
at \eqref{calc:187b} use the common test and the formal identity
\eqref{calc:108f}--\eqref{calc:109i}, exactly as after \eqref{calc:148i}. When
\(3j\le b<4j\) the test quotient of \eqref{calc:155a} applies
since \(M+B>4B\). For the compact source unit use
\(M-2B>2C,\qquad M+I>4B,\qquad M+A>4B ,\)
which follow from \(M>2e+2C,\ 2C+I>2e\).
These give the kernel \eqref{calc:182f}, true ordinary law and
ordinary scalar norm in \eqref{calc:154b}. Hence \eqref{calc:154a} gives the
comparison, also when \(k>4B\) by the same bounds and
the lower ordinary comparison. This proves \eqref{calc:187a}.
\end{proof}

\begin{proposition}[Maximal relative break at the third boundary conductor]\label{calcs:D3.47}
For \(e\ge2\), \(s=16e-5\), \(i\le2e-3\), and \(b'=4e\),
the full signed comparison holds on the entire scalar orbit,
including primitive tests. The comparison uses the genuine
compact polynomial with the full displacement of
\eqref{calc:188a}.
\end{proposition}
\begin{proof}
Take \(e\ge2,\ s=16e-5,\ i\le2e-3,\ b'=4e\), using
\(D/R/F,\theta,\beta,P,\delta,a\) of \eqref{calc:161a}.
Indeed \(12e<s-2i<16e\), so \eqref{calc:129a} and
\eqref{calc:134b} give this arithmetic presentation after
any lower scalar move. Put
\[
 D_0=4e-5/4,\qquad I=i/2\le e-3/2,\qquad
 A=e+I,\qquad n=(s+1)/2=8e-2.
\]
Here \(i\) is odd. Retain the entire displacement
\(\mathcal H=P_N-P\) of \eqref{calc:161c}, with
\(P_N\) the polynomial of the genuine coefficient \(\gamma\)
given by the enhanced block Proposition~\ref{calcs:D2.16}. Then
\begin{equation}\label{calc:188a}
\fitmath{.86\linewidth}{\mathcal H=-aX^3+h_2X^2+h_1X,\qquad
 v_Fh_2\ge-6e+3,\quad v_Fh_1\ge-10e+3,\quad v_Fa=-2e.}
\end{equation}
For the second coefficient use \(v_Rp\ge-6e+3\)
in \eqref{calc:161c}, \(v_R\delta=-4e-i\), and \(i\le2e-3\).
In descending degree the excesses are
\(n-3,\ \ge n+4,\ \ge n-1\). This genuine presentation
has the enhanced label from grade \(n-i\).

\proofstep{1}{Quadratic square approximation and centre substitutions}\hypertarget{proofstep:4661551}{} 

We use the arithmetic test \(H/F\) of break \(j\), coefficient
\(c\) of depth \(t=b/2\), and line \(\xi\), with \(b\ge3j\).
The scalar is absent or has coefficient \(q\) of height
\(h>\max(D_0,t)\). Put
\[
 \begin{gathered}
 B=j/2\le e,\quad d=c+q,\quad z_E=\beta+d,\quad E=D\otimes_F H,\\
 M=\max(D_0,t,h),\quad\lambda=M+vd,\quad
 W=A+r/2,\quad\Gamma=I+r-B,\\
 X=(M-A-e)/2,\quad Y=(M-W)/2,\quad
 p'=e-r,\quad f_1=e-r/2 .
 \end{gathered}
\]
When the scalar is absent omit \(h\) from the maximum.
Here \(r\) is as in \eqref{calc:148b}, so
\(r<e,\ 2\ell=r\), and \(\Gamma\le I<2e-r\).
Write \(T_m=e_{m,E/H}\). Let \(L\) represent
\eqref{calc:127b}, and let \(d_1=d(1)\) be the
second-minor representative of \eqref{calc:131f};
then \(vd_1\ge-(A+e)/2\). When a scalar dominates, the same
constructions apply at the zero test input \(c=0\) on the same \(H\), with
the trivial inducing line and zero test offset.

Take the digit approximation of \eqref{calc:174e} in
the last quadratic extension \(E/(R\otimes_F H)\), whose
trace gain is \(f_1\). The representative calculation in
\eqref{calc:183f} with \(f=e\) gives, on writing
\(x_*=L/z_E\) and \(x_a=d_1r_d/z_E\),
\begin{equation}\label{calc:188e}
\fitmath{.86\linewidth}{\begin{gathered}
 v(r_d^2/d-1)\ge f_1,\qquad
 v(N_{E/H}r_d/d^2-1)\ge D_1=\min(\Gamma+f_1,2f_1),\\
 v(T_2(r_dy)-dT_2(y))\ge2vy+vd+D_1,\\
 v(x_*-x_a)\ge X+p'/2,\qquad vx_a\ge X+\lambda/2.
 \end{gathered}}
\end{equation}
Indeed \(D_1\ge\Gamma+p'=A-B\) and \(A+r\ge2B\),
as required on the open test \(vy>(M-A)/2\) of
\eqref{calc:148h}. The bound on \(x_a\) uses the
displayed bound on \(d_1\). With a dominant scalar one may
take \(r_d=r_q+r_c\) by choosing the digits separately:
the mixed terms in the square and relative quadratic norm
gain \(e,f_1\), respectively.

For the fourth phase the required gain above \(4X\) is
\(2I-B+4e-M-\lambda\le2I-B+1\), because
\(M+\lambda\ge4e-1\). The four gains in the norm expansion
of Proposition~\ref{calcs:D3.42} are
\(W-B,p'+\Gamma,2p',D_1\). After subtracting \(2I-B\)
they are, respectively,
\[
 e-I+r/2,\quad e-I,\quad 2(e-I)+B-2r,\quad
 \min(e-I+r/2,2(e-I)+B-r).
\]
All are at least \(e-I\ge3/2\), using
\(2r\le B+e-I\). The cubic needs gain
\((I-r+4e-M)/2<p'/2\) above \(3X\).
Thus the fourth and cubic phases at the centre are exactly
\begin{equation}\label{calc:188f}
\fitmath{.86\linewidth}{\psi_H\!\left(-\frac{N_D(d_1)d^3}{P(-d)}\right),
 \qquad \psi_D(-d_1^3S'/3),\qquad
 S'=\Tr_{E/D}\frac{dr_d}{z_E^2}.}
\end{equation}
The error in replacing \((S')^2\) by the trace of
\(d^3/z_E^4\) has order at least
\(M+3\lambda+f_1+\ell=M+3\lambda+e>4e+I\).
The doubled product has the same bound. Thus the last
quadratic square approximation retains the precision needed
in the scalar-list comparison.

\proofstep{2}{Signed comparison at \(s=16e-5\)}\hypertarget{proofstep:4664394}{} 

Here \(u=4e-D_0=5/4\) and
\(e-I\ge3/2>u\). The source therefore satisfies the full
range of \eqref{calc:191a}, with exactly the genuine
polynomial \eqref{calc:188a}, taking \(L=-h_1\) there. The uniform proof
uses \eqref{calc:188e}--\eqref{calc:188f} only for the square approximation and
the two substitutions just proved. Its scalar endpoints,
quadratic remainder, compact ordinary law and compensated
norm comparison apply at every scalar height, and its
signed tame descent includes the primitive tests.
\end{proof}

\subsection{Signed comparison and odd tame descent}

\begin{corollary}[Signed comparison through the third boundary level]\label{calcs:D3.48}
Let \(F/\mathbf Q_2\) be finite, let \(e=v_F(2)\), and let
\(s\) be an odd minimum Swan with
\[
 s\ge16e-5,\qquad s>12e.
\]
The local bijection of Proposition~\ref{calc:146h} is a two-sided
supercuspidal correspondence preserving the determinant and
every signed rank-one and rank-two test on the scalar orbits.
\end{corollary}
\begin{proof}
Corollary~\ref{calcs:D3.31} covers \(s\ge16e-3\), so take \(s=16e-5\).
Then \(e\ge2\). We use the two-sided construction, determinant,
scalar and unramified inducing comparisons of Proposition~\ref{calcs:D2.28}.
In the division of Proposition~\ref{calcs:D2.16}, \eqref{calc:140a}, equal increments are covered
by Proposition~\ref{calcs:D3.40}, and all primitive quadratic tests by \eqref{calc:179a}.
For a strict pair write \(i,b'\) for the two compact breaks.
If \(b'\le4e-3\), then \(s>8e+2b'\), so \eqref{calc:187a} applies.
The only larger breaks are \(4e-1,4e\), by the quadratic
break criterion over the first field. The quadratic break criterion over $F$ gives an exhaustive division.
If $i\le2e-3$, use Proposition~\ref{calcs:D3.42} when $b'=4e-1$ and
Proposition~\ref{calcs:D3.47} when $b'=4e$.
If $i=2e-1$, use Proposition~\ref{calcs:D3.44} for either value of $b'$.
If $i=2e$, use \eqref{calc:186a}--\eqref{calc:186j} and descent
for either value of $b'$.
These are the comparisons with ramified quadratic inductions
including their scalar translates. The distinction between $i=2e-1$ and $i=2e$ comes from
the relative Swan $S=s-2i$. At $i=2e-1$ it equals $3(4e-1)$,
whereas at $i=2e$ the least inducing break would be strictly
smaller than $4e-1$.
The proof there uses the tame cubic and the two vanishing
next digits in \eqref{calc:186c}, \eqref{calc:186j}. This establishes the remaining
irreducible tests. Multiplicativity gives the other tests of
these ranks as in Proposition~\ref{calcs:D2.16}. Since the signs hold on the existing
bijection, the inverse requires no new count.

For \(e=1\) the hypotheses of this corollary mean \(s\ge13\).
The case \(s=11\) lies in the range of Proposition~\ref{calcs:D2.28} for scalars
but does not follow from this proof of the rank-two identities.
\end{proof}

\begin{lemma}[Odd tame descent for normalized quotients]\label{calcs:D3.49}
Let \(K/F\) be tame of odd degree \(m_0\), and use the trace
additive character on \(K\). Suppose that \(H\) has no tame
constituent and that every break of \(L\) is strictly less than
the smallest break of \(H\). For \(Z=H\otimes L-(\dim L)H\),
\[
 w_K(Z_K)=w_F(Z)^{m_0}.
\]
The same formula applies to either standard quotient obtained
when one factor is a character. For the absolute root of \(H\)
of even dimension and odd Swan, the residual sign is
\(\delta(\varpi_F)^{\Sw}\), where
\(\delta=\det\Ind_{W_K}^{W_F}1\).
Subject to the scalar constructions and the least-break lemma,
these identities give the simultaneous tame reductions of
Proposition~\ref{calcs:D3.50} and \eqref{calc:234a}.
\end{lemma}
\begin{proof}
For rank two, \eqref{calc:182a} and
\eqref{calc:182c} use the full tame lifting formula of
Proposition~\ref{prop:tamelabel}, also over the relative quadratic base.
The following quotient argument deals with the other powers.

Apply Lemma~\ref{lem:loc-signed-descent} to \(H\) and
\(L-(\dim L)\mathbf1\). The strict break inequality holds in
either order of the irreducible factors after placing the
higher one first. Thus the quotient takes the \(m_0\)-th
power. For the absolute root write \(P=\Ind_{W_K}^{W_F}1\).
The tame representation \(P-m_0\) has determinant \(\delta\),
unramified because every inertia cycle has odd length. By
\cite[4.6]{DeligneHenniart}, its contribution is the same as
that of \(\delta-1\), hence is \(\delta(\varpi_F)^{\Sw H}\)
in the conductor-one convention. The induction constant
satisfies \(\lambda_{K/F}^2=\delta(-1)=1\), so its power
\(\dim H\) is one. This accounts also for a nonnormal cubic.

To check \eqref{calc:189c}, use the unramified and totally ramified steps successively. For degree \(i=2,4\) in the polynomial the unramified trace defect belongs to \(2\OO_F\). The respective ground values have valuation \(>-j/2,-u/4,-u/2\) by the three domain bounds, all strictly greater than \(-e\). For a totally ramified step of odd index \(\rho\), powers of a root of a ground prime give distinct value classes over any of the degree-two or degree-four fields. Traces of powers with exponents \(a\) and \(ia\) vanish for \(0<a<\rho\). On the ground summand both phases are raised to the same power. This proves the asserted transport including \(j=2e\). At the change \(s=6u+1\) the two excesses are at least \(4u+2,6u+3>s/2\), hence after integral rounding the scaled companion errors are ordinary. In \eqref{calc:189d} the relative error has excess \(m'=n'-j'\), since adapting only changes the ordinary companion at that precision. The two possible excesses after taking the absolute norm exceed \(n'\) by \(j'\) and \(n'-2j'\), both positive. This proves transport of the coefficient without transporting any assertion of earlier ordinariness.

At the common coefficient the scalar quotients just proved give the powers for \(1+c/\gamma\) and \(1+\gamma/c\). On the first line the lower scalar twist and on the second the higher scalar reference are evaluated with their actual signs. Every positive odd grade below \(s\) occurs, since the grades are \(s-4h,4h-s\) for integral \(h>0\). The central units give grades divisible by four. Products as in \eqref{calc:107q} with grades \(1,n-1\) give grade \(n\equiv2\bmod4\), since the two factors then belong to the same line. Both labels kill the embedded grade \(s\) by the ordinary law and the vanishing of the residue trace of integral elements in a totally ramified dyadic quartic. This proves \eqref{calc:189e}, including its small cutoffs. The two normalized quadratic-test expressions therefore take the asserted powers by the principal-unit endpoints and central values. Move reciprocal tame twists and unramified twists between the factors to make the lower determinant two-primary, possible by the odd residue-unit order. The same transfer preserves the compact pair, and the standard reference matches separately. The compact quotient now has two-power order since its remaining nonprincipal values are lower central values. The arithmetic quotient has two-power order by \cite[4.2]{DeligneHenniart} for \(L-\dim L\), where the strict gap suffices. Hence these odd powers detect the individual sign.

For \eqref{calc:189f}, wild irreducibility is unchanged at every step. A relative tame cubic over the ramified quadratic is obtained by adjoining a ground cubic radical as shown below, using \(x^2\) for a prime \(x\) of the quadratic field. For the quartic with no intermediate quadratic a fixed partition of its embeddings into two pairs would be a block system, so the three partitions form an orbit. After the cubic the action on the four embeddings remains transitive by coprime degrees. At the single projective break the \(45\) incident flags form an odd set, hence some orbit of Frobenius has odd size. These arguments concern restriction of the arithmetic data only. The compact data come from the separate scalar construction, the polynomial transport and, at the single break, the marked inverse. Thus the reductions hold subject to the scalar constructions and the least-break lemma, with no requirement that a general automorphic base change preserve a matching.
\end{proof}

\begin{proposition}[Odd tame transport for displaced coefficients]\label{calcs:D3.50}
In the range of Proposition~\ref{calc:146h}, let \(s>10e\) be odd,
let \(T\) be a primitive quadratic core and let \(K/F\) be its
tame cubic as in Proposition~\ref{calcs:D1.52}. For every scalar translate of
\(T\), the signed test over \(F\) is equivalent to the induced test
on the restricted pair over \(K\), formed using the local
correspondences over \(K\). This equivalence holds in both depth
orders and for both displaced source families.
\end{proposition}
\begin{proof}
The new point, including the upper order \(t>s/4\), is compatibility of compact coefficients when the relative trace or the quartic polynomial has been displaced.

\proofstep{1}{Preserving dual representatives under tame extension}\hypertarget{proofstep:4674743}{} 

We use the trace character on \(K\), of conductor one. The same
\(d\) works in \eqref{calc:130b} over \(PK/K\) for a first quadratic
\(P/F\). For an equidistant \(D/F\) the same \(D_2,D_4\) work
in \eqref{calc:144b} over \(DK/K\), whenever those formulas are needed
over both fields. In particular the coefficients
\begin{equation}\label{calc:189c}
\fitmath{.86\linewidth}{-N_{P/F}d,\qquad N_{D/F}D_2,\qquad N_{D/F}D_4}
\end{equation}
can be preserved exactly. All grades on the domains of duality
are scaled by the ramification index \(\rho=e(K/F)\).

Indeed write the represented polynomial as \(B_m\), of
homogeneous degree \(m=2\) or \(4\), with representative \(b_m\)
in \(L=P\) or \(D\). Both sides are additive characters
on the indicated ideal by \eqref{calc:130b}, \eqref{calc:144b} over the new field.
The graded conditions use \(v_P y>-j/2\) or
\(v_D y>-3u/2,-u/2\), respectively, in the original units.
If \(K/F\) is totally ramified, take \(\pi_K^3\) a ground
uniformizer, by tameness and surjectivity of cubing on principal
units. The three summands \(y_a\pi_K^a\), \(y_a\in L\),
\(a=0,1,2\), have distinct valuation classes modulo the value
group of \(L\). Hence each belongs to the ideal. For \(a=1,2\)
both phases are trivial by
\begin{equation*}
\fitmath{.987\linewidth}{\Tr_{K/F}\pi_K^a=
       \Tr_{K/F}\pi_K^{ma}=0.}
\end{equation*}
For \(a=0\) both phases are cubes of the ground ones.
No cyclicity of the ramified cubic is needed.

For the unramified cubic use an integral basis of residue
lifts, also a basis over \(L\). Each term \(y c\), with
\(y\in L,\ c\in\OO_K\) a basis element, again lies
in the required ideal. The linear phase comes from
\(y\Tr_{K/F}c\), while the polynomial phase
uses \(B_m(y)\Tr_{K/F}(c^m)\).
Their equality follows from
\begin{equation*}
\fitmath{.987\linewidth}{\Tr(c^m)-(\Tr c)^m\in2\OO_F,
            \qquad v_F B_m(y)>-e .}
\end{equation*}
For the second inequality the three strict bounds, in order,
are \(-j/2,-u/4,-u/2\), by \(j\le2e,\ u<2e\)
and the second-minor gain \(2u\) in quartic grades.
This proves \eqref{calc:189c}.

We also record how the arithmetic offsets change over a tame extension.
This calculation is independent of the bound on \(s\).
Let \(L\) be a finite extension of \(\mathbf Q_2\) and let
\(\phi\) on \(L^\times\) have Swan \(m>0\) and true
coefficient \(a\) for the raw character \(\psi_L\), so
\(\phi(1+x)=\psi_L(ax)\) for \(v_Lx>m/2\).
Choose \(u_a\) first on \(v_Lx>m/4\) by
\[
 Q_\phi(x)=\psi_L(ax)/\phi(1+x)
     =\psi_L(ax^2/2-ax^3/3-u_a x).
\]
Indeed the quotient \(Q_\phi(x+y)/(Q_\phi(x)Q_\phi(y))\)
is \(\phi(1+xy/(1+x+y))\). Its increment is ordinary.
Replacing the reciprocal by \(1-x-y\) costs order \(>m\),
so division by the quadratic and cubic phases leaves an
additive character. For a tame step \(L'/L\) of ramification index
\(\rho\), use \(\psi_{L'}=\psi_L\circ\Tr_{L'/L}\).
If \(4v_{L'}x>\rho m\), the first three minors \(T,U,V_3\)
of \(x\) over \(L\) have orders \(>m/4,m/2,3m/4\),
respectively. Dividing the norm by \(1+T\) and applying
the ordinary law to the remaining increment gives
\[
 \frac{\psi_{L'}(ax)}{\phi(N_{L'/L}(1+x))}
   =Q_\phi(T)\psi_L(-a(U+V_3-TU))
   =\psi_{L'}(ax^2/2-ax^3/3-u_a x).
\]
The discarded terms have degree at least four and the last
equality uses the exact second and third Newton identities.
Thus \(a\) is still ordinary above \(\rho m/2\), and the
same offset works down to grade \(\lfloor\rho m/4\rfloor+1\).

For the repeated lines of \eqref{calc:192a} in a retained
strict tower \(D/R/F\) of breaks \(l,2e\), use the notation
\(f=l/4,\ V=s/4-e-3f\ge0\) of that calculation. Here
\(m=s-4(e+f)=8f+4V\). The scaled lower grade
\(l'=2\rho(f+V)+1/2\) satisfies
\(4l'-\rho m=4\rho V+2>0\), including \(V=0\).
Also \(\omega_{DK/RK}=\omega_{D/R}\circ N_{RK/R}\)
by reciprocity, so the raw trace shift \(\delta_R\)
of \eqref{calc:149b} over \(R\) remains available alongside
the second shift in \eqref{calc:189c}.
At \(s=5j\) in Proposition~\ref{calcs:D5.6}, \(m=2j\) and the new
grade is \((\rho j+1)/2\), earlier by \((\rho-1)/2\)
than \(\rho(j+1)/2\). These assertions concern norm
pullbacks of the individual characters. Upon choosing a
different inducing line, take its true coefficient and
choose its offset on that line by the same product law.

\proofstep{2}{Keeping the compact coefficient}\hypertarget{proofstep:4676984}{} 

Write \(s'=\rho s,\ n'=(s'+1)/2\). Wild inertia is unchanged
under tame restriction. In dimensions two and four the
parameters of odd Swan remain irreducible. Indeed the
unramified orbit length divides the Swan, so the restriction
to inertia is irreducible. The orbit of a wild constituent
under the procyclic tame inertia quotient has odd length
dividing a power of two, hence length one. Its multiplicity
is one by cyclic Clifford theory. Thus already the wild
restriction is irreducible. The Swan and the conjugate
increments scale by \(\rho\), the latter also directly by
using a normalized uniformizer formed from a ground one
and a power of \(\pi_K\) in the ramified case. The exponent
of the old uniformizer can be chosen odd, preserving each
relative distance.

For equal increments use a true arithmetic coefficient
\(\beta\). Its ordinary law persists at the scaled true
midpoint by the tame trace and norm, as in Proposition~\ref{calcs:D3.40}.
If \eqref{calc:144a} applies over both fields, \eqref{calc:189c} preserves the
entire polynomial \eqref{calc:144h}. If the original construction
uses Proposition~\ref{calc:131}, its coefficient continues to work, by the
same argument as Proposition~\ref{calcs:D3.40}. In the one transition
\(s=6u+1,\ \rho=3\), the new construction uses Proposition~\ref{calcs:D2.10}.
The two changes \(C_2X^2,-C_4X\) have original excess at
least \(2(s-4u),3(s-4u)\) by \eqref{calc:144b}. Both exceed \(s/2\)
in this transition. Their scaled excesses are therefore
at least \(n'\), so the companion change back to the
original displaced coefficient preserves the ordinary
matrix character and compact type. This also explains why
the transition does not require identifying the two
ordinary field labels before transport.

For strict pairs the case \(s>6j\) was proved in Proposition~\ref{calcs:D3.40},
using only \eqref{calc:137b} and the rank-two assertion \eqref{calc:182a}.
Suppose \(5j<s<6j\) and use \eqref{calc:141b}, with first field \(P\).
Put \(j'=\rho j,\ m'=n'-j'\). Transport the relative
rank-two coefficient \(\pi_P^j\beta\) by \eqref{calc:182a}, using the
trace of the conductor-one normalization over \(P\).
The corresponding raw coefficient is still \(\beta\).
Adapt the new relative presentation by \eqref{calc:140c} if necessary.
Its normalized quadratic polynomial changes in excess at
least \(m'\), also in the raw coordinates by scaling or
inverting the uniformizer. This retains relative break
strictly greater than \(j'\), since \(m'>j'\).
Now add the shift \(-N_{P/F}d\) to the relative trace,
the same on both polynomials by \eqref{calc:189c}. The change in
the absolute quartic polynomial has excess at least
\begin{equation}\label{calc:189d}
\fitmath{.86\linewidth}{\min(m'+2j',2m')>n'.}
\end{equation}
Indeed if \(Q_*\) is the shifted relative polynomial and
\(E\) its change, the two terms of the difference are
\(\Tr_{PK/K}(\overline{Q_*}E)\) and
\(N_{PK/K}E\). Every coefficient of \(Q_*\) has nonnegative
excess, and the relative trace gains \(2j'\) in quartic
grades. This proves \eqref{calc:189d}. The companion move therefore
restores the original displaced compact coefficient over
\(K\). No assertion that the transported relative label is
ordinary at the earlier adapted grade is required.

\proofstep{3}{Embedded units and the two references}\hypertarget{proofstep:4680285}{} 

In both cases take the resulting compact coefficients and
their genuine labels. Denote the original compact quartic
field by \(D_N\), its coefficient by \(\gamma\), and the
labels by \(\Lambda,\Lambda_K\). The common coefficient
and the signed scalar factors of Proposition~\ref{calc:146h} give
\begin{equation}\label{calc:189e}
\fitmath{.86\linewidth}{\Lambda_K(x)=\Lambda(x)^3\qquad
                  (x\in\OO_{D_N}^{\times}) .}
\end{equation}
This is exactly the argument of \eqref{calc:154i} on the two scalar
lines, ground units and \eqref{calc:107q}. Only the ordinary compact
matrix law is needed at the final cutoff. Norm transitivity
includes the scalar pullbacks. For the quadratic test use
\eqref{calc:182a} at the genuine ground compact coefficient \(c\).
Every embedded principal unit thus has its cubed label.

Absorb lower scalar moves first. For \(k>t\) use \eqref{calc:103d}
and the square of the translated quartic standard root,
exactly as in Proposition~\ref{calcs:D3.40}. For \(t>k\) the scalar can be absorbed
in the test whenever it is below \(t\), and the reference
is the fourth power of that test root. Concretely the
two polynomial units for this upper order are
\begin{equation*}
\fitmath{.987\linewidth}{N_{H_N/F}(1+\gamma/c),\qquad
       N_{D_N/F}(1+\gamma/c)}
\end{equation*}
in the two respective fields, as in \eqref{calc:170a} with compact
coefficients. Both are principal by the strict depth gap.
Their labels cube by \eqref{calc:189e} and the quadratic assertion,
and the remaining determinant at \(N_{H_N/F}c\) and the
additive trace factor cube directly. The same calculation
holds for a lower translate absorbed in the test by using
its translated compact coefficient in \eqref{calc:182a}.

For the arithmetic quotient pair the tame permutation minus
three and the lower parameter minus its dimension against
the higher one, as in \eqref{calc:154i}. Its value over \(K\) is the
cube of its ground value. To descend, transfer a tame and
unramified twist between the factors so that the determinant
of the lower one has two-power order, as at the end of
Proposition~\ref{calcs:D1.52}. The needed roots on residue units exist since the
residue multiplicative group has odd order and both ranks
are powers of two. The two normalized roots then have
two-power order by the same determinant argument and the
principal units above. Cubing is injective on them.
Restoring the matched reference proves the equivalence. Thus
on a range stable under the indicated tame scaling, the induced
comparison suffices for the primitive tests.
\end{proof}

\chapter{Joint comparison below the high-test bound}\label{ch:joint}

Below the bound for high tests, terms from both norm expansions
can contribute to the same additive character. We organize the
comparison by the distances between conjugates. This gives a common
coefficient for the repeated lines and separates the cases on the
two sides of the last permutation break.

\section{Quadratic towers and the first break}\label{app:D4}\runningguide{Part \thepart\quad\S\thesection\qquad Quadratic towers and the first break}

We express the two norm expansions in terms of the distances between conjugates. Here $I$ is half the first break, $C$ is the second distance and $2B$ the least inducing break of the quadratic core. The norm expansions use the actual levels, including the equality at the midpoint. References to a narrower range in an intermediate calculation are used with the bounds proved in \S\S\ref{app:D5}--\ref{sec:end-D5}.

\subsection{Reduction to ramified quadratic towers}

\begin{proposition}[Simultaneous reduction to ramified quadratic towers]\label{calcs:D4.1}
For the rank-two comparisons of Proposition~\ref{calc:146h} at odd
\(s>10e\), at most two successive tame cubic extensions reduce
the problem to parameters
\begin{equation}\label{calc:189f}
\fitmath{.86\linewidth}{{Y=\Ind_{R/F}\Ind_{D/R}\theta,
 \qquad T=\Ind_{H/F}\xi,\qquad
 [D:R]=[R:F]=[H:F]=2 ,
 }}
\end{equation}
where all three quadratic steps are ramified. The test may
be chosen of least inducing break \(j\), so \(3j\le b\) for
core Swan \(b\). The reduction includes scalar translates and
preserves the equivalence of signed comparisons using the compact
types over the final field.
\end{proposition}
\begin{proof}
In \eqref{calc:189f} the letters denote the data after extension.
At each step the scaled Swan \(s\) remains odd and satisfies
\(s>10e\). We use the compact types of Proposition~\ref{calcs:D2.28}.

First reduce a primitive test by Proposition~\ref{calcs:D3.50}. For a further
tame cubic the proof of Proposition~\ref{calcs:D3.50} works unchanged
for an already induced odd-Swan test. Indeed \eqref{calc:182a}
is for any odd-Swan quadratic, the two reference arguments
only require the strict slope gap, and the quadratic
inducing field remains a field by coprimality. Mackey's
formula has a single double coset, and the restriction
is irreducible by the wild inertia argument above. One
can take the least-break presentation anew at the end.

For the source over the current field use \eqref{calc:140a}. In a
strict pair it is induced from the rank-two block \(V\)
over the first quadratic \(R\). If \(V\) is primitive,
take the tame cubic \(L/R\) of Proposition~\ref{calcs:D1.52} making it induced.
It is \(RK\) for a tame cubic \(K/F\). This is immediate
for the unramified cubic. Otherwise \(L=R(\sqrt[3]{x})\)
with \(v_Rx=1\). If \(\pi_F\) is a uniformizer, then
\(x^2/\pi_F\) is a unit of \(R\). Choose a ground unit
\(a\) having its residue, possible by total ramification.
The quotient \(x^2/(a\pi_F)\) is a cube in \(R\) by
Hensel's lemma. Hence \(K=F(\sqrt[3]{a\pi_F})\) works,
since a cube root of \(x^2\) also generates \(L/R\).
This requires no roots of unity in \(F\). Induction
commutes with this restriction by the same single-coset
argument. The relative inducing quadratic is ramified
since the relative Swan is odd.

In the equidistant alternative the arithmetic induction
is from a quartic field \(D\). If it has no intermediate
quadratic, act on the three partitions of its four
embeddings into pairs. A fixed partition would give
an intermediate quadratic by the block criterion. Thus
the action on the three partitions is transitive. The
stabilizer of one gives a cubic \(K/F\), necessarily
tame. The four embeddings remain transitive over \(K\)
by coprimality. The stabilized partition now supplies
a quadratic intermediate field in \(DK/K\). Total
ramification of the quartic persists, and transitivity
of induction gives \eqref{calc:189f}.

Here is the comparison when a new inducing field is chosen.
For a block \(V\) over \(L\), let \(J/L\) be any ramified
quadratic of break \(a\) inducing it by a character \(\xi\).
For a test \(U\) of dimension \(d\), induction and the projection
formula, with the trace additive character over \(J\), give
\[
\begin{aligned}
 w_L(V\otimes U)&=\lambda_{J/L}^{\,d}
     w_J(\xi\otimes U|_{W_J}),\\
 \Sw_L(V\otimes U)&=\Sw_J(\xi\otimes U|_{W_J})+da .
\end{aligned}
\]
These identities apply to each inducing choice separately,
also with source and test interchanged. In particular one
retains the induction constant of the chosen field and uses a
true coefficient for its character of Swan \(\Sw_L V-a\).
For two successive inductions one has
\(\lambda_{D/F}=\lambda_{R/F}^2\lambda_{D/R}
=\omega_{R/F}(-1)\lambda_{D/R}\). The two Swan corrections for a line add to
\(2\operatorname{break}(R/F)+\operatorname{break}(D/R)\).

On the compact side the rank-two class is fixed before making
this choice. One can use the actual coefficient of
\eqref{calc:182a} for that class, with the valuation sign there.
If the relative label requires adaptation, \eqref{calc:189d}
returns the quartic type to its embedded coefficient. Thus the
comparison uses the same compact class even when there is no
common inducing line. The ordinary offsets are chosen afresh on
the new line as in the proof of Proposition~\ref{calcs:D3.50}.

Each step identifies the normalized discrepancies by
cubing, with injective descent as in Proposition~\ref{calcs:D3.50}. Thus no
compatibility of a conjectural automorphic base change
is needed. In particular a uniform proof for the ramified
tower pairs \eqref{calc:189f} over all dyadic fields at odd \(s>10e\)
would complete the rank-two part of Proposition~\ref{calcs:D2.28}. The argument
does not transfer a theorem at a single fixed unscaled Swan.
\end{proof}

\begin{proposition}[An improved uniform bound for strict pairs]\label{calcs:D4.2}
For a strict pair \(i<l=b'\) at odd minimum Swan \(s\),
put \(D_0=s/4\) and \(C=l/4\). The full signed comparison,
including primitive tests and all scalar translates, holds whenever
\begin{equation}\label{calc:190a}
\fitmath{.86\linewidth}{{\qquad D_0>\max(3e,\ 2e+2C-1/2).\qquad}}
\end{equation}
\end{proposition}
\begin{proof}
Put \(I=i/2\), \(A=I+C\), and \(w=4A\).
After \eqref{calc:187a} and Corollary~\ref{calcs:D3.31}, only the following boundary
remains, with \(l\) odd and
\begin{equation*}
\fitmath{.86\linewidth}{2e<l\le4e-3,\quad
        D_0=2e+2C-1/4,\qquad s=8e+2l-1 .}
\end{equation*}
Indeed the maximal break \(4e\) would give \(s\ge16e-1\),
and \(4e-1\) would give \(s\ge16e-3\). Thus \(C\le e-3/4\),
\(I\le e\), and \(D_0>3C+e\). In particular \(s-2i>3l\)
and the induction and first-field conventions of \eqref{calc:184a}, \eqref{calc:187a}
apply throughout, also after lower scalar moves.

We use \(B=j/2,\ k=\max(D_0,h),\ M=\max(k,t),\ z=\beta+q,\ d=c+q,\ Q=z^2+pz+n_T,\ V=\alpha z/Q\)
as in Proposition~\ref{calcs:D3.38}, writing \(n_T=N_{H/F}c\), \(p=\Tr_H c\).
Set \(\lambda=M+v d\). As usual a scalar is absent or dominant.
For the compact differential \(v V=M-2B+M-k\).

\proofstep{1}{Correction vanishing on the odd line}\hypertarget{proofstep:4689062}{} 

For \(i<2e\) we have \(I\le e-1/2\) and \(D_0>2A+1/2\).
Take \(K=\max(l,\lceil w/2\rceil),\ f=K/4\) in Proposition~\ref{calc:131}.
The proof of \eqref{calc:182f} gives \(\mu=\theta/\Lambda\) trivial
above order \(2C\). We only need one improvement in the case
\(B=e,\ M=D_0,\ q=0\): here \(V\) agrees with \(\alpha/\beta\)
modulo orders \(>2C\), since \(M-t\ge3/4\) and
\(v(\alpha/\beta)=2C-1/4\). In fact
\begin{equation}\label{calc:190c}
\fitmath{.86\linewidth}{\mu(1+\alpha/\beta)=1 .}
\end{equation}
In the first quotient of \eqref{calc:118c}, translate as at the end
of \eqref{calc:180a} using the true midpoint \(Y_0=(D_0-A)/2\).
The scalar second minor at that midpoint has margin
\(2Y_0+I-2e=C-1/4>0\) by \eqref{calc:139c}; its polar has the
larger trace gain. Thus the formal quotient is one.
The cubic character is trivial above \(w-K\le2i\) in
quartic grades, and here \(4(2C-1/4)>2i\).
The norm supplement has margin
\(s-6e-4F_*>0\), where \(F_*=C+I/2\) and \(v d_1\ge-F_*\).
This proves \eqref{calc:190c}. All other orders in this case have
\(vV>2C\).

\proofstep{2}{The two break orders for \(i<2e\)}\hypertarget{proofstep:4690171}{} 

We use Proposition~\ref{calcs:D3.6}, so \(M\le4B\). Thus \(B\ge D_0/4>C\).
These estimates and the proof below apply also over the
tame cubic of Proposition~\ref{calcs:D3.40} with \(j=b/3\) in ground units. In
particular if \(B<e\), then \(2B\le2e-1/3\), so
\(M>2B+2C\). If \(B=e\), a dominant scalar still gives
\(M>2B+2C\).

For \(B>F_*\) apply \eqref{calc:182d} with \eqref{calc:190c}. Its bound
\(P>2C\), \(P=M-2B\), is used for the source kernel and
the finer averaging with a dominating scalar. The former
was just checked, and the latter always has the strict
bound. For \(q=0\) the required precision when
\(4B-M-A\ge0\) is just \(4B-M-A<B-A+I/2\) as in Proposition~\ref{calcs:D3.38}.
The other source bounds follow from \(D_0>4f,\ f\ge C\)
and \(M>3B\).

For \(B<F_*\) repeat \eqref{calc:187d}--\eqref{calc:187f}. Here \(r<C\) and
\(A>B\). The only relaxation is \(M\ge2B+2C-1/4\).
To check it put \(u=4C+I-M\). We still have
\begin{equation*}
\fitmath{.987\linewidth}{u<\min(C,I,2C-I),\qquad
             M>2C+B+I,\qquad M>3C+I .}
\end{equation*}
We use \(I\le e-1/2,\ B\le e,\ C\le e-3/4\).
The proof of \eqref{calc:184f} uses \(B>C\) and is unchanged.
At the centre and at \(v y\ge Y\) the second bound of
\eqref{calc:187e} is needed in its full strength only with a scalar.
Indeed \(p_*+\gamma=A-B\), so the proof there gives
\begin{equation*}
\fitmath{.987\linewidth}{vT_2(x_*)\ \ge\ 2X+\min(I,A-B)
          \ \ge\ \min(M-2C,M-C-B).}
\end{equation*}
At orders \(\ge Y\) use \(2W-2\gamma=2C+2B-r\).
Thus without a scalar the bound \(M/2-1/8>(M-B)/2\)
suffices. All remaining expansion bounds follow from
\(M\ge2e+2C-1/4\) with \(C\le e-3/4,\ I\le e-1/2\):
in particular \(3M>8C+4I,\ M>3C+I,\ M>2A\).
In \eqref{calc:187f} the fourth pure error for \(B>I\) has strict
margin \(2C-B-u=M-2C-I-B>0\); for \(B\le I\) use
\(2C-I-u>0\). The cubic test uses \(D_0>3C+f\) and,
at \(B=I\), \(I>u\). Finally \(M+A>4B\), and when
\(q\ne0\), \(M+I>4B\), since \(2B<2C+I\).
This proves \eqref{calc:154b} by \eqref{calc:190c} and finishes this order.

For \(B=F_*\), \eqref{calc:184a} applies directly when \(M>4C+I\).
Indeed its joint argument uses precisely \(M>4C+I\);
for the prescribed cubic use \(D_0>3C+f\) again.
Otherwise \(B=e,\ q=0,\ M=4C+I-\epsilon\) with
\(\epsilon=1/4\) or \(0\), and \(r=C\).
We use \eqref{calc:184d}, \eqref{calc:184f} and the two-set localization of \eqref{calc:187a}.
Here \(\gamma=\min(I/2,2\ell),\ p_*=C-2\ell\).
The preceding test bound \(M/2-1/8\) follows at the centre
from \(p_*+\gamma\ge I/2\). On the middle lattice,
\begin{equation*}
\fitmath{.987\linewidth}{2Y+\gamma-M/2=C-I/2-\ell+\gamma-\epsilon/2>-\epsilon/2,
       \qquad 4Y+B-M\ge2C-I/2-\epsilon>0 .}
\end{equation*}
Both alternatives for \(\gamma\) use \(2\ell\le C\)
and \(I<2C\). The substitution for \eqref{calc:184f} uses
\(\gamma+I/2\ge A-B\) on its open test ideal.
The first bound of \eqref{calc:187e} uses \(A>B\). The expansion
bounds of \eqref{calc:187a} hold with \(2\ell\le C\), and the
scalar terms can be omitted since \(q=0\).
The fourth term is one by \(4X+B-M=B-I-\epsilon>0\).
The cubic has raw margin \(\ell-\epsilon/2\). If
\(\epsilon=1/4\), then \(\lambda\ge3/4\); by \eqref{calc:184f}
and \(q=0\) the centre gains \(\min(p_*,\lambda)/2\)
over \(X\). This kills the cubic since \(p_*=C-2\ell\)
and \(C>1/4\). If \(\epsilon=0\) only \(\ell=0\)
needs checking. Now \(M=t>D_0\); replace \(z_E\) by \(c\)
in the cubed approximant of \eqref{calc:184f}, with positive error
gain. Its terms are products of elements of \(D\) and
\(RH\) of the indicated orders, since \(r_c\in RH\).
Their traces to \(D\) gain \(r=C>\ell\), killing the
last residue. The prescribed cubic has the same strict
bounds \(M+B>4C+I,\ D_0>3C+f\). This finishes \(i<2e\).

\proofstep{3}{The arithmetic coefficient for \(i=2e\)}\hypertarget{proofstep:4693936}{} Now suppose \(i=2e\). 

Now \(I=e,\ A=e+C,\ w=4e+l,\ s=2w-1\).
We first handle the ramified inducing tests over the
original field. The forward argument of \eqref{calc:187b} still puts
the arithmetic coefficient on the compact side. Indeed
\(S=4e+2l-1>3l\), and the polynomial weight estimate of
\eqref{calc:134c} gives \(D_*=4e-1\). At the arithmetic uniformizer
the relative compact polynomial has order at least
\(2+D_*\), and its conjugate has order at least
\(2+\min(2i,D_*)\), by comparison with the conjugate
arithmetic polynomial and \eqref{calc:133b}. Thus the absolute excess
is at least \(2D_*=8e-2>w=(s+1)/2\).
The companion movement \eqref{calc:116c} preserves the compact group
and character. This argument requires only the weight
inequality for the movement, even though \(D_*<2i\).

Take \(K=l,\ f=C,\ G=4e,\ H_0=2e+l\) as in \eqref{calc:187b}.
All digit bounds there hold and the new grades are
\begin{equation}\label{calc:190d}
\fitmath{.86\linewidth}{(I_N,L_N,J_N,L'_N)=
 \begin{cases}
 (2e+l,\,2e,\,h_0+1,\,h_0),&N=s,\\
 (2h-2e+1,\,2h-2e-l,\,2h-h_0,\,2h-h_0),&N=4h>s,
 \end{cases}
 \qquad h_0=(w-1)/2,\quad D_0=h_0+1/4 .}
\end{equation}
All inequalities following \eqref{calc:187c} persist except \(4L'_s>s\);
one has \(4L'_s=4h_0=s-1\). In the norm perturbation
one only needs \(4L'>4h\), so the equality matters
solely at \(h=h_0\). The two margins for \eqref{calc:122h} are
positive as in \eqref{calc:187c}, using \(l\le4e-3\); the first
is one at \(h=h_0\). The cubic projection now uses
\((s+G)/2-3H_0+w=4e-l-1/2>0\), and the norm relation
uses \(s-4H_0+w=4e-l-1>0\).
Consequently \(r_0\delta_0\) of \eqref{calc:183c} is a character
by the formal and supplementary relations. It kills grades
\(v_0>2l+1\). Indeed the odd-line estimates for the
formal quotients and norm term are \(v_0-2l+1\) and
\(v_0-2l-1\), respectively. We use the cubic bound, ground
restriction and \eqref{calc:107q} as in \eqref{calc:182f}.

We calculate the missing scalar phase. We use
\(\psi_{\rm res}(a)=(-1)^{\Tr_{k_F/\mathbf F_2}a}\)
on the common residue field. For any totally ramified field
\(T\) in this calculation use a uniformizer \(\pi_T\)
with norm-compatible choices down a tower. Write \(a'\)
for the residue of \(a\pi_T^{-v_T a}\) for \(a\ne0\).
Define the nonzero constants \(L_T\) by
\(\psi_T(\pi_T^{-w_T}[a])=\psi_{\rm res}(L_T a),\)
where \(w_T\) is the intrinsic wild different parameter
and brackets are Teichm\"uller representatives. In particular
\(w_F=0\), and we keep the actual \(L_F\). Compatible
uniformizers have \(\pi_T^{[T:T_0]}/\pi_{T_0}\) of residue
one since all the ramification degrees here are powers of two.

At \(h=h_0\) and scalar coefficient \(t_0\), the selected
class of \eqref{calc:122e} is \(x_{t_0}+\pp_D^{h_0}\).
On this class the cubic and mixed norm changes vanish
by \eqref{calc:190d}; only \(\psi_F(-t_0 N_D y)\) at the change
\(y\) remains. The centred formal Gaussian there is the
unshifted quadratic refinement \(Q_\theta(y)\). Indeed
\(J_{4h_0}=h_0\), so the scalar second-minor phase is
canceled by the linear term \(d(t_0)y\) of the translation.
The cubic of \(Q_\theta\) vanishes at this grade.
On \(y=\pi_D^{h_0}[a]\) modulo the next grade the pure
norm phase is \(\psi_{\rm res}(L_F t_0' a^4)\).
The polar of \(Q_\theta\) on this quotient has coefficient
\(L_D\beta'\), since \(2h_0=s-w\). Completing the square
gives the additional factor
\begin{equation}\label{calc:190e}
\fitmath{.86\linewidth}{Z(t_0')=Q_\theta(\pi_D^{h_0}[b])^{-1},\qquad
             b=(L_F t_0')^{1/4}/(L_D\beta') .}
\end{equation}
Set \(Z(0)=1\).

This extends to a character \(\zeta\) trivial on grade
three and on ground elements and \(\beta\). Indeed write
a principal unit modulo grade three as
\(1+[v]\pi_D+[u]\pi_D^2\). For a grade-one scalar
increment \(t_0/\beta\), \(t_0'=\beta' v\).
To order two it is a fixed unit times a ground digit
times \(\pi_D\), so its second digit has the form
\(\rho v\) with fixed \(\rho\) in the residue field.
The polar of \(v\mapsto Z(\beta'v)\) is the additive
character of \(v_1v_2\) given by
\begin{equation*}
\fitmath{.987\linewidth}{D(a)=\psi_{\rm res}\!\left(
       \frac{\sqrt{L_F\beta'}\, a^{1/4}}{L_D\beta'}\right).}
\end{equation*}
Thus \(Z(\beta'v)D(u-\rho v)\) is multiplicative by the
two-digit product rule. There are no carries at these
grades since \(v_D(2)=4e\). Extend trivially on the
residue units and choose the uniformizer value so that
\(\zeta(\beta)=1\) and the ground uniformizer also has
value one. To see compatibility, the fourth power of
a normalized uniformizer agrees with a ground element
through grade \(G\) by \eqref{calc:139c}, and \(\beta\) has odd
grade; equivalently one may start with the uniformizer
a ground multiple of \(\beta^{\pm1}\). These choices
give the same character on principal units.

The correction is therefore
\begin{equation}\label{calc:190f}
\fitmath{.86\linewidth}{\mu=\theta/\Lambda=r_0\delta_0\,\zeta .}
\end{equation}
Indeed on every other shift both odd lines begin at grade
at least three, and zero shift and ground restrictions
are unchanged. This character kills grades \(>2l+1\),
so the output is ordinary on grade \(w>2l+1\).
The signed scalar comparisons and compact separation at
the common coefficient give \eqref{calc:190f}.

\proofstep{4}{The joint integral and the grade-two sign}\hypertarget{proofstep:4699258}{} 

Include all ramified test breaks \(B\le e=I\) and all
\(b\ge3j\). We use \eqref{calc:187d}--\eqref{calc:187f}. We have \(r<C\),
\(2\ell=r\), and
\begin{equation*}
\fitmath{.987\linewidth}{u=4C+I-M\le2C-I+1/4<\min(C,I),\qquad
                u-\lambda\le2C-I .}
\end{equation*}
Equality in the last bound requires \(t=M=2A\):
a dominating scalar has height at least \(2A+1/2\), and
if \(M=D_0\) we have \(q=0,\ \lambda\ge3/4\).
The centre approximation \eqref{calc:184f} and the first estimate
of \eqref{calc:187e} are unchanged. At the centre the second coefficient
has order at least \(\min(M-2C,M-C-B)\), by \(p_*+\gamma=A-B\);
at \(v y\ge Y\) use \(2W-2\gamma=2C+2B-r\).
Both estimates exceed \(M/2\) in the scalar case, and are
at least \(M/2-1/8>(t-B)/2\) without a scalar.
The expansion inequalities of \eqref{calc:187f} hold by
\(C\le e-3/4,\ M\ge2e+2C-1/4\). On the middle lattice
the fourth term is killed by
\(4Y+B-M+\lambda=M+\lambda-2A+B-r>0\).
Thus the quotient is \eqref{calc:187f} at \(x_*\).

For the cubic comparison use \(p_*\) and
\(2(F_*-B)\) as in \eqref{calc:187a}, adding \(\lambda\) to the
second when \(q=0\) by the orders of \(r_c\) and \(d_H(1)\).
Both precisions exceed \(u-r\) except possibly when
\(B=I,\ r=0,\ t=M=2A\). In this last case keep the
\(d_H(1)\) term of \eqref{calc:184f}. Here \(r_c\in D\) and
\(z_E\) may be replaced by \(c\) in every extra term,
which already has the required gain \(u/2\) before this
replacement. These terms become products from \(D,H\),
so trace to \(D\) gains \(B>0=\ell\) and kills them.
The rest of the cubic proof of \eqref{calc:187a} applies:
\(D_0>3C+f\) and the precision in the squared comparison
is \(I\). At \(B=I\) the two cubics vanish individually.

The fourth target over order \(4X\) is
\(I-B+u-\lambda\le2C-B\). The odd changes gain \(W-B\),
strictly sufficient since \(I>C\). The mixed second change
gains \(p_*+\gamma=A-B>2C-B\); for the omitted
\(H\)-representatives use
\(2(F_*-B)+\gamma>2C-B\) when \(B<I\), and
\(\ge2C-I\) at \(B=I\), strict unless \(r=0\).
At \(r=0,\ B=I\) retain that term in the approximant:
both \(d_1 r_c/z_E\) and \(d_H(1)r_c/z_E\) are sums
of products from \(D,H\) with the stated order bounds.
For the mixed second term, after division by the first
nonzero leading approximant their quotient is
\(d_H(1)/d_1\), a product with second-minor gain \(I\).
This gives the missing strictness. The same argument works
by homogeneity if a coefficient has higher order.
The pure fourth error from these omitted terms has gain
\(4(F_*-B)>2C-B\) for \(B\le I\).
The norm of \(r_d\) has sufficient precision by
\(2I-B>2C-B\) or by \(\min(C,I)>2C-I\) at equality.

For the pure error at precision \(p_*\), the gain \(2p_*\)
is greater than \(2C-B\) if \(B=I\).
In fact \(j=i=2e\) implies \(r<I/2\). All quadratic
characters of maximal break have the same top digit:
the squares of \(1+\pi_F^e[x]\) on grade \(2e\) give
a codimension-one additive image \(x^2+\varepsilon x\)
with \(\varepsilon\ne0\). The product of two such
characters therefore has smaller break and has the same
restriction to \(R\) as the test character. Restriction
below the first break gives \(r<I/2\) by \eqref{calc:148b}, also
in the split case.
For \(B<I\) we have \(2p_*=2C-B\). Thus the sole
remaining contribution can occur at
\begin{equation}\label{calc:190g}
\fitmath{.86\linewidth}{q=0,\qquad t=2A,\qquad B<I .}
\end{equation}
In \eqref{calc:190g} use \eqref{calc:184f} on the closed ideal
\(v y\ge(M-A)/2\), with \(M=2A\). Relative to that
proof the \(\beta\)-norm is still killed as \(M>D_0\),
the substitution \eqref{calc:127d} is strict by \(2I-B>A-B\),
and the source second-minor representative still works
since \(\ell=B/4>0\). The term
\(\psi_D(N_{E/D}(r_c y))\) in \eqref{calc:148h} must be retained.
Let \(d_E\) represent \(\psi_D(N_{E/D}x)=\psi_E(d_E x)\)
on \(v x\ge-A/2\), possible by the trace gain \(\ell\).
Closed-ideal duality gives
\begin{equation*}
\fitmath{.987\linewidth}{v\left(x_*-\frac{r_c(d_1+d_E)}{z_E}\right)
                         >X+p_*/2 .}
\end{equation*}
Signs on the last digit have no effect.
Here \(v d_E=-A/2-\ell\); the \(H\)-representative
can be dropped since \(2(F_*-B)>p_*\).
The additional pure fourth term is consequently
\begin{equation}\label{calc:190h}
\fitmath{.86\linewidth}{\psi_H(N_{E/H}d_E/c).}
\end{equation}
Indeed \(N_{E/H}r_c\) agrees with \(c^2\), and
\(N_{E/H}z_E\) with \(c^4\), to positive relative
precision. The order of the argument in \eqref{calc:190h} is \(-B\).

\proofstep{5}{Evaluating the three possible signs}\hypertarget{proofstep:4703833}{} 

At all other orders than \(q=0,\ t=2A\),
\(\zeta(Q)=1\). Indeed the normalized test polynomial
has no term through grade two, using the quadratic trace
gain, the odd half-integral test depths and integral
dominant heights. Its dominant monomial is ground or
\(\beta^2\). Also \(\mu(1+V)=1\) by \eqref{calc:190f} and the
kernel above, except possibly at \(B=I,\ M=D_0\).
There \(V\) agrees with \(\alpha/\beta\) through
grade \(2l+1\) since \(\lambda\ge3/4\), so \eqref{calc:190c}
applies with \eqref{calc:190d}. Thus the actual source and the
formal expression agree at these orders. If \(q=0,\ t=2A\),
the grade-two part of the normalized polynomial is
\(\beta^2/n_T\). It is the leading square of \(t_0/\beta\)
with \(t_0'=(\beta')^2/c'\). Hence by \eqref{calc:190e}
\begin{equation}\label{calc:190i}
\fitmath{.86\linewidth}{\zeta(Q)=Z(t_0')^2
         =\psi_{\rm res}\left(\frac{L_F}{L_D^2 c'}\right).}
\end{equation}
Here the middle expression is the polar at \(b,b\);
the last equality uses invariance of the absolute residue
trace under squaring.

For \(B<I\), \(E\) is totally ramified in \eqref{calc:190g}.
We use \(\pi_D=N_{E/D}\pi_E,\ \pi_H=N_{E/H}\pi_E\)
and their common norm in \(F\).
The leading coefficient of \(d_E\) is
\(\sqrt{L_D}/L_E\) by testing its identity at \(v x=-A/2\).
We need the relation
\(L_E^4=L_D^4 L_H/L_F .\)
Indeed \(E/D\) has intrinsic break \(8\ell=j<i\).
For a quadratic extension with ground and top leading
constants \(L_1,L_2\), normalized to conductor exponent
one on the base field, the associated quadratic character has
top residue coefficient \(L_1^2/L_2^2\).
To see this test the norm representative of \eqref{calc:130b} at
a unit to get leading digit \(\sqrt{L_1}/L_2\), then
take the negative norm by \eqref{calc:130c} and apply the ground
character. For \(E/D\) normalize by multiplying both
arguments by \(\pi_D^{-w}\); this leaves constants
\(L_D,L_E\) with the chosen uniformizers.
On \(D\)-grade \(j<i\), the norm of \(1+y\) down to
\(F\) gives the fourth power of the leading digit of \(y\)
at grade \(j\): the other terms are deeper by \eqref{calc:139c}
and \(A>3B/2,\ I>B\). Since the quadratic character
of \(E/D\) is \(\kappa\circ N_D\), we obtain
\(L_D^2/L_E^2=(L_F^2/L_H^2)^{1/4}.\)
This proves the relation. By taking the fourth power
of the leading digit of \(d_E\), \eqref{calc:190h} is exactly \eqref{calc:190i}.

For \(B=I\) there is no contribution \eqref{calc:190h}, but
\(V\) now has grade \(2l+1\) and agrees with
\(\alpha\beta/n_T\) through this grade. In \eqref{calc:190f} the
formal part is one by its odd-line estimate, and the
cubic and \(\zeta\) are one. The norm part at this upper
shift is \(\psi_F(N_D(d_1)\alpha/n_T)\), since
\(n_T/\alpha\) has height \(H_0\).
The leading digit of \(d_1\) is \(\sqrt{L_R}/L_D\):
in \eqref{calc:131f} at grade \(-2e\) the second minor gives just
the leading trace of \(N_{D/R}\) by \(C>e/2\).
Here use compatible uniformizers for \(D/R/F\) and for
\(H/F\) with agreeing norm residues in \(F\). The top
quadratic-character coefficient calculated above gives
\(\alpha'=L_F/L_H^2\), and \(L_H=L_R\) by the common
maximal digit. Thus this norm phase has residue expression
\begin{equation*}
\fitmath{.987\linewidth}{\psi_{\rm res}\left(
   \frac{L_F^2 L_R^2}{L_D^4 L_H^2(c')^2}\right)
              =\psi_{\rm res}\left(\frac{L_F}{L_D^2 c'}\right).}
\end{equation*}
It too equals \eqref{calc:190i}. These comparisons allow an arbitrary
leading ground additive character.

For clarity, the formal comparison with both supplements
uses \(r_0\delta_0\) in place of \(\mu\) at \(Q\).
Restoring the label therefore contributes
\(\zeta(Q)\) to the compact quotient, and the unit in
the differential contributes \(\mu(1+V)\).
The arithmetic side has the additional \eqref{calc:190h} exactly
in \eqref{calc:190g}. Thus \eqref{calc:190i} gives equality in both cases.
As in \eqref{calc:187a}, for \(b\ge4j+1\) take the common test;
the source unit \(V\) need not occur then and \(B=I\)
at \(t=2A\) necessarily has \(b<4j\).
For \(3j\le b<4j\) one has \(M+B>4B\) and
\(M+I>4B\), so the genuine quotient and ordinary
differential of \eqref{calc:155a}, \eqref{calc:154a} apply with exactly the
correction retained above.

\proofstep{6}{Primitive tests at \(i=2e\)}\hypertarget{proofstep:4708110}{} Keep \(i=2e\) and take a primitive quadratic test. 

We use Proposition~\ref{calcs:D3.40}. Over an unramified cubic the preceding argument
applies without any change of grades. Over the totally
ramified tame cubic, for this paragraph alone use the
scaled \(e,l,w,s,I,C,A,B\). Then
\begin{equation*}
\fitmath{.987\linewidth}{i=2e,\quad l\le4e-9,\quad s=2w-3,\quad
 D_0=2A-3/4,\quad B\le e-1/2,\quad
 t\le3e-3/2,\quad k-t\ge9/4 .}
\end{equation*}
The last bound follows from the original odd half-integral
test depth and \(D_0>3e\) in the original scale.
The companion comparison at the start of \eqref{calc:190d} now
has \(D_*=4e-3\), so \(2D_*>w\) and again one can put
the compact label at the true coefficient. Both
over the ground field and over the cubic these compact
presentations have all signed scalar comparisons by Proposition~\ref{calcs:D2.16}.
Their embedded unit values therefore obey \eqref{calc:182b}.

Only the scalar correction on units of grade at least
nine, on ground factors, and at \(z\) is required.
Indeed \(v(z/\beta-1)\) is not used when the scalar is
dominant: then \(4v(\beta/q)\ge9\). For either test
polynomial, compact or arithmetic,
\(Q_i/z^2-1\) has grade at least \(4(k-t)\ge9\).
On these units, and at \(z\), the above scalar argument
gives precisely \(r_0\delta_0\), with no last-digit
factor. To check this, at \(N=s\) the grades of \eqref{calc:190d}
are now
\((2e+l-1,\ 2e-1,\ (w-1)/2,\ (w-3)/2).\)
Keep the same upper row for \(4h>s\).
On lower and upper odd lines of grades at least five
the inequalities following \eqref{calc:187c} hold, replacing
\(4L'>N\) by \(4L'>4h\) in the scalar fourth term.
Indeed the lower heights are \(\le(w-3)/2-1\) and
the upper heights are \(\ge(w-1)/2+1\).
This also gives both strict margins for \eqref{calc:122h}.
The projection and norm relation use
\(4e-l-3/2>0,\ 4e-l-3>0\), respectively.
Thus the actual character agrees on the indicated
odd lines with the formal character and supplements;
at zero shift use \eqref{calc:122f} without a fourth term.
Together with the ground restriction this suffices by
\eqref{calc:107q}, since the first missing grade congruent to two
modulo four here is ten, obtained with five and five.
One can use \eqref{calc:169a} for the formal relations, independently
of any values assigned to the two excluded odd grades.
The same argument as for \eqref{calc:190d} gives the kernel above
grade \(2l+3\), now using the norm bound \(v_0-2l-3\).
If \(4v V\le2l+3\), then \(q=0\), and \(V\) agrees
with \(\alpha/\beta\) beyond this cutoff by \(k-t\ge9/4\).
The proof of \eqref{calc:190c} applies on this odd line since \(M-2B>2C\) and
\(s-3j-H_0>0\).

Finally \(B<I,\ r=B/2,\ I-C\ge9/4\). All centre and
expansion estimates above hold in this scale.
In particular \(M-2B>2C\), so both second-coefficient
bounds are strict even for a scalar.
For \(q=0\), \(u\le2C-I+3/4<C\) and
\(u-\lambda<2C-I\) by \(k-t\ge9/4\).
For a dominating scalar \(M\ge2A+3/2\), giving the
same strict bounds directly. Thus both supplements match
with no residual sign. This proves the induced comparison
over the cubic at the required normalized units, and
\eqref{calc:182b}--\eqref{calc:182c} descend the signed comparison. This
completes \eqref{calc:190a}.
\end{proof}

\subsection{Polynomial transport and the interval of test depths}

\begin{proposition}[Full polynomial transport at maximal relative break]\label{calcs:D4.3}\label{calc:191l}
For a strict pair with odd \(s\), suppose
\begin{equation}\label{calc:191a}
\fitmath{.86\linewidth}{{D_0=s/4=4e-u,\quad I=i/2,\quad b'=4e,
                     \qquad 0<u<e-I.}}
\end{equation}
Then every signed test agrees on the entire scalar orbit,
with no restriction on the ramified test break. The comparison
uses the full cubic, quadratic, and linear displacement of the
genuine compact polynomial.
\end{proposition}
\begin{proof}
The bound on \(u\) gives \(D_0>3e+I\), so the block is induced as in
\eqref{calc:161a} and \(3b'<s-2i<4b'\). We use \eqref{calc:149b} over \(R\).
We retain the full displacement in \eqref{calc:161c}. Write
\begin{equation*}
\fitmath{.987\linewidth}{\begin{gathered}
 D/R/F,\quad P(X)=N_D(X-\beta),\qquad P_*=P+H_*,\qquad
 H_*=-aX^3+h_2X^2-LX,\\
 Y=N_{D/R}\beta,\quad B_0=N_{R/F}Y,\quad
 p_0=\Tr_{D/R}\beta,\quad
 a=\Tr_{R/F}\delta,\quad
 L=\Tr_{R/F}(\delta\bar Y),\\
 h_2=N_{R/F}\delta+\Tr_{R/F}(\delta\bar p_0),
 \qquad v\delta=-2e-I,\quad v a=-2e .
\end{gathered}}
\end{equation*}
Here \(\beta\) is the true arithmetic coefficient,
\(\gamma\) the compact coefficient of polynomial \(P_*\)
in its genuine field \(D_*\), and \(v\) extends \(v_F\).
All different and trace gains are in ground order; in particular
\(0<I<e\). Tensor products below are étale algebras, with their total traces and norms. The estimates apply on every
field component, including a repeated quadratic field. Write
\(d_1\) for the second-minor representative of \eqref{calc:131f}.
The norm-representative argument following \eqref{calc:175j}, using only the two breaks, gives
\begin{equation}\label{calc:191b}
\fitmath{.86\linewidth}{v d_1=-e-I/2,\qquad
        N_{D/R}d_1/(-\delta)\in U_R^{2e}.}
\end{equation}
Let \(Q=N_{H/F}(X+d)\), where \(H/F\) is a ramified
quadratic test, \(d=c+q\), and the depths of \(d,\beta\)
are distinct. Take an exact signed ground presentation
\(f(\beta)=Q(\beta)\) as in \eqref{calc:163b}, including a ground
multiple, and write
\(f/Q=1+P J/X^4,\qquad \operatorname{wt}J>0\)
in the weighted Gauss valuation with \(\operatorname{wt}X=-D_0\).
The denominators are products with a unique dominant monomial.
The positive weight follows by normalizing at the dominant
monomial, applying the signed unit presentation, and clearing
these denominators. Put \(\varepsilon_J=\operatorname{wt}J>0\).

We use a square approximation \(r_t\in D\) of each ground
shift \(t\), now by digits in the last extension
\(D/R\), so \(v(r_t^2/t-1)\ge e\) for \(t\ne0\).
For \(E=D\otimes_F H\) take \(r_d\) by the same construction
in \(E/(R\otimes_F H)\) as in \eqref{calc:188e}. In the notation
of \eqref{calc:148b}, \(r<e,\ 2\ell=r\), and the relative square
precision is \(e-\ell\). Put
\begin{equation*}
\fitmath{.987\linewidth}{S=\sum m_t\frac{t r_t}{(\beta+t)^2},\qquad
 S'=\Tr_{E/D}\frac{d r_d}{(\beta+d)^2},\qquad
                    g(X)=-H_*(X)J(X)/X^3 ,}
\end{equation*}
where \(m_t\) are the signed multiplicities in \(f\).
Omit a zero shift. The assertion is
\begin{equation}\label{calc:191c}
\fitmath{.86\linewidth}{{\psi_D\!\left(\frac{d_1^3}{3}(S-S')\right)
      =\psi_F\!\left(\Tr_{D_*/F}g(\gamma)
                         -\Tr_{D/F}g(\beta)\right).
 }}
\end{equation}
Thus one can keep the entire projection error in \eqref{calc:125c}.
It is exactly the trace change in the transport of \eqref{calc:163c}.
The compact transport will use the ordinary law at
\(m_0=D_0-2e\), proved below in \eqref{calc:199c} before any multiplication of the list.
The argument also applies after common normalization of \(f,Q\).

\proofstep{1}{Differentiating the even part of a logarithmic derivative}\hypertarget{proofstep:4715343}{} 

We prove
\begin{equation}\label{calc:191d}
\fitmath{.86\linewidth}{(S-S')^2\equiv\frac{\Tr_{R/F}Y}{Y}
                 J'(\beta)\pmod{v>4e+I}.}
\end{equation}
All summands of the two sums before tracing have orders
at least \(D_0/2\). Their doubled products have orders
at least \(D_0+e>4e+I\). The square approximation in
the ground shifts has this same precision after scaling.
The one for \(d\) gains \(e-\ell\) before tracing and
\(\ell\) on tracing, also sufficient. We can replace
\((\beta+t)^4\) by \((\beta^2+t^2)^2\), and likewise
for \(d\), at the same precision.

Work with the even variable \(V=X^2\), of weight \(-2D_0\).
In calculations on a rational expression of weight \(b\),
errors of weight at least \(b+e\) arising from multiples
of two may be discarded. More precisely we use the indicated
nominal lower bounds for \(b\), without raising the error
threshold when terms cancel. The projections to the even
and odd powers preserve weighted lower bounds: expand the
denominators in the smaller monomials, or multiply numerator
and denominator by the denominator evaluated at \(-X\).
The operators \(X\,d/dX\) and \(V\,d/dV\) also preserve
these bounds.

The even part of \((f/Q)'/(f/Q)\), of nominal weight
\(D_0\), is
\begin{equation*}
\fitmath{.987\linewidth}{F(V)=\sum m_t\frac{t}{V+t^2}-
                   \Tr_{H/F}\frac{d}{V+d^2}}
\end{equation*}
modulo weight \(\ge D_0+e\). Indeed take the even part of
each reciprocal linear factor. In particular
\(F(V)+VF'(V)\) at \(V=\beta^2\) gives \((S-S')^2\)
to the required precision.

Set \(P_2(V)=V^2+(\Tr_{R/F}Y)V+B_0\).
Then \(P(X)\equiv P_2(X^2)\) modulo weight
\(\ge -4D_0+e\), by the odd trace gain \(e+I\)
and \(v p_0\ge-D_0+e\). Write \(J=J_0(V)+XJ_1(V)\).
Taking the derivative of \(1+PJ/X^4\), and using that
both the derivative of the even polynomial and the even
powers in \(J\) contribute multiples of two, gives
\begin{equation*}
\fitmath{.987\linewidth}{\frac{(f/Q)'}{f/Q}\equiv
            \frac{P_2 J_1}{V^2+P_2 J}\pmod{\operatorname{wt}\ge D_0+e}.}
\end{equation*}
The denominator has its indicated weight since \(f/Q\)
is a unit of the weighted valuation with a unique dominant
monomial. For the even part multiply by the conjugate
denominator. Consequently
\begin{equation*}
\fitmath{.987\linewidth}{F(V)\equiv
 \frac{P_2 J_1(V^2+P_2 J_0)}
      {(V^2+P_2 J_0)^2-V P_2^2 J_1^2}
                \pmod{\operatorname{wt}\ge D_0+e}.}
\end{equation*}
At \(V=\beta^2\), \(P_2\) vanishes through relative
order \(e\) in the sense \(vP_2(\beta^2)\ge-4D_0+e\).
After applying \(1+V\,d/dV\) the only surviving term
is \(P_2'J_1/V\), from differentiating the initial
\(P_2\). We can replace \(P_2'\) by
\(\Tr_{R/F}Y\), \(J_1\) by \(J'(\beta)\)
and \(V\) by \(Y\), since \(\beta^2/Y\) agrees with one
to relative order \(e\). This proves \eqref{calc:191d}.

\proofstep{2}{Common quadratic remainder in both phases}\hypertarget{proofstep:4718305}{} 

Put \(T=\Tr_{R/F}Y\) and \(D_2=S-S'\).
The proof of \eqref{calc:191d} bounds its
discarded terms at order at least \(D_0+e\), so
\(2vD_2\ge D_0+I\). Hence
\[
 v(d_1^2D_2)\ge-(I+u)/2>-A/2,
 \qquad A=e+I.
\]
The factor \(1/3\) can be removed in the character: its
error, including the trace gain, has order at least
\(e-u/2>0\). Apply
\eqref{calc:131f} to \(d_1^2D_2\).
The norm of its relative trace vanishes since
\(v(d_1^2D_2)+e>0\). The relative norm of \(D_2\)
agrees with its square to relative order \(e\).
Together with \eqref{calc:191b} and \eqref{calc:191d}, this gives
\[
 \psi_D(d_1^3D_2/3)
  =\psi_F\!\left(\Tr_{R/F}
                   \frac{\delta^2 T}{Y}J_1(Y)\right).
\]
The error in \eqref{calc:191d} may here be taken in \(R\), after
replacing \(D_2^2\) by its relative norm. Its order
\(>4e+I\) is sufficient: multiplication by \(\delta^2\)
costs \(4e+2I\), and tracing gains \(I\).

Reduce \(J_1(V)\) exactly modulo \(V^2-TV+B_0\):
\(J_1(Y)=j_0+j_1Y\). Expansion at the dominant denominator
preserves weight, so
\(v j_0\ge D_0+\varepsilon_J\) and
\(v j_1\ge3D_0+\varepsilon_J\).
The exact identities
\[
 \Tr\delta^2=a^2-2N\delta,\qquad
 T\Tr(\delta^2\bar Y)
       =L^2+a^2B_0-4(N\delta)B_0
\]
show that the phase is
\begin{equation*}
\fitmath{.86\linewidth}{\psi_D(d_1^3D_2/3)=\psi_F(\Xi_J),}
\end{equation*}
where the middle coefficient is retained:
\begin{equation}\label{calc:199b}
\fitmath{.86\linewidth}{\Xi_J
       =j_0(a^2+L^2/B_0)+j_1Ta^2.}
\end{equation}
Indeed the omitted terms \(4j_0N\delta\) and \(2j_1TN\delta\)
have orders at least
\(2(e-I)-u+\varepsilon_J\) and
\(e-I-u+\varepsilon_J\), respectively, both positive.

For the companion trace put \(g=-H_*J/X^3\).
The weighted companion matrices differ to relative order
\(m_0=D_0-2e\). Terms beyond the first variation have
order at least \(-2e+2m_0+\varepsilon_J>0\), also for
rational functions by the convergent inverse expansion.
The first variation is exactly
\[
 -\Tr_{D/F}
           \frac{H_*(\beta)g'(\beta)}{P'(\beta)}.
\]
The trace divided by \(P'(\beta)\) extracts the \(X^3\)
coefficient of the remainder modulo \(P\). Its nominal
order is \(-u+\varepsilon_J\).
The term \(h_2/X\) gains at least
\(\min(e,2(e-I)-u)>u\) over weight \(-2e\).
The other discarded derivatives and cross products gain \(e>u\).
Thus it remains to extract \(X^3\) from
\(X^3(a^2+L^2/X^4)J_1(X^2)\).
We may use \(V^2-TV+B_0\): the even polynomial of \(P\)
has middle coefficient \(+T\), but the sign change costs
at least \(e\), as does \(P-P_2(X^2)\).
The desired coefficient is therefore
\[
 [V]\big((a^2V+L^2/V)(j_0+j_1V)
                    \bmod(V^2-TV+B_0)\big)
       =j_0(a^2-L^2/B_0)+j_1Ta^2.
\]
Its difference from \(\Xi_J\) has order at least
\(e-u+\varepsilon_J>0\). This proves
\eqref{calc:191c} without a bound \(u<I\).

\proofstep{3}{The displacement in the second minor}\hypertarget{proofstep:4721240}{} 

Put \(A=e+I\). To avoid ambiguity in the following formulas,
write \(E_2=e_{2,D/F}\), \(T_i=e_{i,E/H}\).
For a ground argument \(y\), use \(T_2=E_2\).
Set
\begin{equation*}
\fitmath{.987\linewidth}{\mathcal X_y=\frac{H_*(-y)}{P(-y)},\qquad
 M=\max(D_0,-v y),\qquad m=M-2e.}
\end{equation*}
Then
\begin{equation}\label{calc:191f}
\fitmath{.86\linewidth}{v\mathcal X_y\ge m,\qquad
         yT_2(d_1/(\beta+y))\equiv\mathcal X_y
                    \pmod{v>2e}.}
\end{equation}
Here \(y\) may also be the test argument \(d\), or zero.
In the geometric expansion of \(1/(\beta+y)\) every
summand is a product from the source and the test.
Hence we have the product estimates of \eqref{calc:148d}, with gain
\(I\) on \(T_2\) and \(A\) on polar products.
In the quadratic decomposition of \(T_2\) the norm of the
relative trace gives order at least \(m+2e-I>2e\)
after multiplication by \(y\). For the trace of the
relative norm, using \eqref{calc:191b} costs only an error of order
\(\ge m+e>2e\). In both estimates we use the source
trace gains \(e,I\) termwise on products, even if \(R=H\).
This leaves
\begin{equation*}
\fitmath{.987\linewidth}{-y\Tr_{RH/H}
                    \frac{\delta}{Y+p_0 y+y^2}.}
\end{equation*}
Here and below \(RH=R\otimes_F H\).
Putting this over \(P(-y)\) gives the negative of
\(\mathcal X_y\) apart from the norm term
\(y^2N_{R/F}\delta/P(-y)\), of order at least
\(2M-4e-2I>2e\). The sign costs \(e+m>2e\).
The first bound follows from the weighted bounds of \eqref{calc:191c}
or this calculation.

\proofstep{4}{Scalar endpoints with all intermediate grades}\hypertarget{proofstep:4722851}{} 

Write \(Q_\chi(v)=\psi_F(tv)/\chi(1+v)\) for a scalar
ordinary at \(t\), and analogously \(Q_\xi\) with coefficient
\(c\) over \(H\). Define \(r_0\) by \eqref{calc:107c} using the
quadratic part of \eqref{calc:122c}, and \(\delta_{\rm nm}(t)\),
\(\delta_{\rm cub}(t)\) by the two phases in \eqref{calc:122h}
using our \(r_t\). Then
\begin{equation}\label{calc:191g}
\fitmath{.86\linewidth}{\frac{\theta(\beta+t)}{\Lambda_*(\gamma+t)}
 = r_0(\beta+t)\delta_{\rm nm}(t)\delta_{\rm cub}(t)
                         \psi_F(-a+t\mathcal X_t).}
\end{equation}
We prove this directly. We use \(y=t\) in \eqref{calc:191f} and put
\begin{equation*}
\fitmath{.987\linewidth}{X=(M-A-e)/2,\qquad Y_s=(M-A)/2,\qquad
 X_0=(D_0-A-e)/2 .}
\end{equation*}
The arithmetic character is ordinary at the true midpoint.
Thus \eqref{calc:122c} holds for \(v x\ge X_0\), since \(4X_0>D_0-A\).
On \(v x\ge X\) the scalar trace is ordinary since
\(X+A>M/2\). The second minor has order at least \(m\).
Keep \(Q_\chi(E_2(x))\) there, without any ordinariness
hypothesis at \(m\). Write \(S_i=e_{i,D/F}(x)\). Factor the norm first at
\(1+S_1\), then at \(1+S_2\), retaining
\(S_3-S_1S_2+S_4\) in the remaining ordinary exponent.
The three increments have orders at least
\(\min(3X+A,4X)>2e,M/2\) by \(M>3e+I\);
their products with \(S_2\) are killed by \(m+2e=M\).
The denominator errors are killed by
\(2(X+A)>M,\ 4X+2A>M,\ 5X+A>M\).
Finally
\(S_3-S_1S_2=(\Tr_D x^3-S_1^3)/3\)
and \(3(X+A)>M\). Thus the actual to formal ratio
of integrands is
\begin{equation*}
\fitmath{.987\linewidth}{\psi_D(-(\beta+t)x^3/3)\,
        \psi_F(-t N_D x)\,Q_\chi(E_2(x)).}
\end{equation*}
This also follows by factoring the norm successively at
one plus each of its first two increments. For every
\(v x\ge Y_s\) all three phases are one, using
\(M>2A,\ 2Y_s+I=M-e>M/2\).
On \(v x>Y_s\) the formal integrand is
\(\psi_D(-d(t)x)\) by \eqref{calc:131f}. Its polar selects
\(x_t=d(t)/(\beta+t)\) modulo \(v x\ge Y_s\).
As in \eqref{calc:148a}, additive translation for the formal integral
and multiplicative translation for the actual integral
give the ratio at the centre. Indeed \(v x_t\ge X>0\)
by \eqref{calc:131f}, so the ordinary phase holds past
\(M-A-X<M-A\), giving the correct conductor. On the
selected coset use the two coordinates \(x_t+x\) and
\(x_t+(1+x_t)x\), with the same unit Jacobian.

For \(h=-v t\) the relative square approximation gives
\begin{equation*}
\fitmath{.987\linewidth}{v(d(t)-d_1r_t)\ge-(h+A)/2,\qquad
 v(N_Dr_t/t^2-1)\ge A .}
\end{equation*}
In fact the relative norm of \(r_t\) agrees with \(t\)
to relative order \(e\). Thus
\(E_2(r_t x)-tE_2(x)\) has order at least
\(2v x-h+\min(I+e,2e)=2v x-h+A\), by the quadratic
decomposition. Apply \eqref{calc:131f} on \(v x>(h-A)/2\).
The norm assertion follows by taking the second norm.
This proves gain \(e/2\) on the error in \(x_t\) over \(X\).
In \(E_2(x_t)\) the pure error gains \(I+e\) over \(2X\)
and the polar at least \(A\). Consequently \eqref{calc:191f} gives
\(E_2(x_t)\equiv\mathcal X_t\pmod{v>2e}.\)
Replacing one by the other in \(Q_\chi\) has no effect.
Indeed the difference is ordinary and its product with
either argument has order \(>M\) (if \(M>4e\) both
arguments are already ordinary). For the fourth norm,
expanding in the relative error gives gain at least
\(\min(A,e+I,2e)=A>2I+u\) over \(4X\), sufficient
since \(M-4X=2I+4e-M\). For the cube the required
gain over \(3X\) is \(M-A-3X\le(I+u)/2<e/2\).
This proves \eqref{calc:122h} with just the extra factor
\(Q_\chi(\mathcal X_t)\), with the trivial conventions
at \(t=0\) and nonpositive heights. In the scalar
comparison the changed norm argument contributes
\(\chi(1+\mathcal X_t)\), so the product is
\(\psi_F(t\mathcal X_t)\). The trace contributes
\(\psi_F(-a)\). Since \(s=4D_0>12e\), the scalar
comparison of Proposition~\ref{calcs:D2.16} applies to this enhanced pair.
For the later use at \(s>10e\), the same scalar comparison is
provided by Proposition~\ref{calcs:D2.28}. Cancelling the unchanged scalar reference in \eqref{calc:107c}
therefore proves \eqref{calc:191g}. On a ground multiple the ratio is
\(\Delta_{D/F}\).

\proofstep{5}{Ordinary compact law from scalar endpoints}\hypertarget{proofstep:4726839}{} 

For this genuine compact label one has the stronger law
\begin{equation}\label{calc:199c}
\fitmath{.86\linewidth}{\Lambda_*(1+x)=\psi_{D_*}(\gamma x)
                  \qquad(vx\ge m_0),\qquad m_0=D_0-2e.}
\end{equation}
Here \(m_0>A\), and both sides are multiplicative on the
indicated ideal since \(2m_0+A>D_0\).
On \(R^\times\) the relative central character and
\eqref{calc:130i} give
\(\theta\,\omega_{D/R}\); the unramified normalization
is trivial on units. These two factors are ordinary on
this ideal, since \(2m_0>D_0-A\) and \(m_0>e\).
Their linearizer is \(p_0+\delta=\Tr_{D_*/R}\gamma\).

For the lower odd line write \(x=t/\gamma\).
Its order at least \(m_0\) means \(h=-vt\le2e\).
The ordinary-midpoint proof on the two odd lines in Proposition~\ref{calcs:D3.37} applies to the formal quotient
in \eqref{calc:191g}: its perturbation at \((D_0-A)/2\) has positive
margin \(m_0-A=e-I-u\).
Equivalently, translate on the open ideal above that midpoint;
the scalar second-minor phase vanishes on the closed ideal
and the two polar coefficients differ by a principal unit.
For the upper odd line \(x=\gamma/t\), one has
\(h\ge D_0+m_0\). Both formal Gaussians in the upper
quotient of \eqref{calc:107c} localize to order
at least \((h-A-e)/2>(D_0-A)/2\), using \(d(t)\) and
translation above \((h-A)/2\). The source refinement is
one there. The upper formal quotient is consequently one
after division by \(\Delta_{D/F}(t)\).

Both supplements of \eqref{calc:191g} vanish on these two lines.
If $h\le2e$, the norm and cubic margins are
$4D_0-10e-2I$ and $2D_0-5e-I/2$, respectively.
If $h\ge D_0+m_0$, they are $h-4e-2I$ and $h/2-2e-I/2$,
respectively.
All four margins are positive by \(D_0>3e+I\).
Below, the degrees in \(H_*\) give
\(v(t\mathcal X_t)\ge2D_0-2e-2h>0\).
Above, \(t\mathcal X_t-a\) vanishes: the denominator
correction gains \(\min(2m_0,m_0+A)>2e\), and
the \(h_2,L\) terms have orders at least
\(\min(h-4e-2I,h-D_0-e)\) and \(2m_0-2e\).
The two upper linear phases agree because
\[
 \frac{\Tr_{D_*/F}\gamma^2
                  -\Tr_{D/F}\beta^2}{t}
       =\frac{2a\Tr_D\beta+a^2-2h_2}{t}
\]
has positive order. Applying \eqref{calc:191g}, divided by its zero
endpoint below and its ground endpoint above, therefore
gives the ordinary values on both odd lines.

The elements \(1,Y,\gamma,\gamma^{-1}\) have four distinct
valuation classes modulo \(\mathbb Z\). Successive removal
of their leading terms factors every unit of order at least
\(m_0\) into units from \(R\) and the two odd lines;
the positive-order products converge. Continuity and
multiplicativity prove \eqref{calc:199c}.

\proofstep{6}{Transport of the exact scalar list}\hypertarget{proofstep:4729557}{} 

Multiply \eqref{calc:191g} on the exact list of \eqref{calc:191c}.
The formal factor respects exact relations by
\eqref{calc:107e}--\eqref{calc:107o}, \eqref{calc:114c}, and the norm term does so by \eqref{calc:118b},
since its traced error on the quotient list has order at
least \(e-I-u+\varepsilon_J>0\). Apply \eqref{calc:167c} to
the displacement. Its excess over the expression on \(Q\)
is the trace of
\begin{equation*}
\fitmath{.987\linewidth}{\frac{\beta H_*(\beta)}{P'(\beta)}
           \left(\frac{f'}f-\frac{Q'}Q\right)(\beta)
                       =-g(\beta).}
\end{equation*}
Replacing the compact argument \(f(\gamma)\) by \(Q(\gamma)\)
adds the trace of \(g(\gamma)\), by \eqref{calc:199c},
since the compact increment has order at least \(m_0\).
The difference cancels the change
of the cubic in \eqref{calc:191c}. We obtain
\begin{equation}\label{calc:191h}
\fitmath{.86\linewidth}{\frac{\theta(Q(\beta))}{\Lambda_*(Q(\gamma))}
   =r_0(Q(\beta))\,D(d)\,\psi_F(-2a)\psi_H(d\mathcal X_d),
 \quad
 D(d)=\psi_H\!\left(-\frac{N_Dd_1\,d^3}{P(-d)}\right)
                        \psi_D(-d_1^3S'/3).}
\end{equation}
Only a value of the cubic on the chosen list was used.
We use the same formula for the zero input \(d=q\),
choosing \(r_q\in D\) as in \eqref{calc:191g}, or normalize both
sides by the ground multiple in \eqref{calc:170a}.

\proofstep{7}{Joint localization with both middle increments}\hypertarget{proofstep:4730949}{} 

We use the arithmetic least-break test \(H/F,\xi,c\) of
\eqref{calc:188e}, with \(t=b/2\ge3B,\ B=j/2,\ d=q+c\). The scalar
is either absent or dominates both \(t,D_0\), with ordinary
coefficient \(q\) of height \(h\). Set
\begin{equation*}
\fitmath{.987\linewidth}{\begin{gathered}
 M=\max(D_0,-v d),\quad \lambda=M+v d,\quad
 z_E=\beta+d,\quad W=A+\ell,\quad \Gamma=I+r-B,\quad
 m=M-2e,\\
 X=(M-A-e)/2,\quad Y_J=(M-W)/2,\quad
 p'=e-r,\quad f_1=e-\ell .
 \end{gathered}}
\end{equation*}
We include the zero test input \(c=0,\xi=1\) when the
scalar dominates, with the same \(H\) and zero test offset.
By \eqref{calc:148b}, \(r<e,\ 2\ell=r,\ \Gamma\le I<2e-r\).
Let \(L_E\) represent \eqref{calc:127b} with its minus sign on
\(v y>Y_J\). Put
\(x_*=L_E/z_E,\ x_a=d_1r_d/z_E,\ x_b=x_*-x_a\).
Exactly \eqref{calc:188e} holds:
\begin{equation}\label{calc:191i}
\fitmath{.86\linewidth}{\begin{gathered}
 v x_a\ge X+\lambda/2,\quad v x_b\ge X+p'/2,\quad
 D_1=\min(\Gamma+f_1,2f_1),\\
 v(N_{E/H}r_d/d^2-1)\ge D_1,\qquad
 v(T_2(r_d y)-dT_2(y))\ge 2v y+v d+D_1 .
 \end{gathered}}
\end{equation}
Indeed \(D_1\ge A-B,\ A+r\ge2B\), precisely the two
inequalities in that proof. At the zero input \(r_q\in D\)
also has the required relative square and norm precision
in \(E/RH\) by the original \(D/R\) construction.

The two substitutions in \eqref{calc:188f} are strict. For the
norm the required gain over \(4X\) is at most
\(2I-B+u\). As in \eqref{calc:188f} all four gains \(W-B,\ p'+\Gamma,\)
\(2p',D_1\) exceed \(2I-B\) by at least \(e-I>u\).
For the third use \(2r\le B+e-I\), immediate if \(B\le I\)
and otherwise equivalent to \(B\le e\). For the cube
the required gain is \((I-r+4e-M)/2<p'/2\).
Thus these two phases at \(x_*\) are exactly \(D(d)\).

At the centre put
\(U=T_2(x_*),\qquad Z=T_2(x_b).\)
Then
\begin{equation}\label{calc:191j}
\fitmath{.86\linewidth}{U=\mathcal X_d+Z+\epsilon,\quad
 vZ\ge m+e-B,\qquad
            v\epsilon>M/2,\quad v\epsilon+B>2e .}
\end{equation}
For \(M\ge4e\) in \eqref{calc:191f} its error has the stronger
bound \(m+\min(e,M-2e-2I)\), from the same calculation.
In general the three errors here come from \eqref{calc:191f},
the replacement of \(r_d\) with gain \(D_1-I\) above
\(m\), and polars with gain at least \(W-B-I\).
We have
\begin{equation*}
\fitmath{.987\linewidth}{D_1-I=\min(e-B+\ell,2e-r-I),\qquad
 W-B-I=e-B+\ell>u/2 .}
\end{equation*}
For \(B\le I\) use \(e-I>u\), and for \(B>I\)
use \(e-B+\ell\ge e/2-I/4\). Both gains exceed
\(u\) after adding \(B\). The bound for \(Z\)
uses \(\Gamma+p'=I+e-B\). This proves \eqref{calc:191j},
with \(vU\ge m\) in all cases.

For \(v y\ge Y_J\) one has
\(vT_2(y)\ge M-e-B+\ell>M/2\). On both sets
\(vT_1>(M-B)/2\) by \eqref{calc:148d} and the trace gain on
\(Y_J\). Also the ground trace has order \(\ge X+W>M/2\).
In the expansion of \eqref{calc:126c} keep both second increments,
over \(H\) and over \(F\), without assuming they are
ordinary. More precisely factor \(1+S_1\), then \(1+S_2\).
The next increment starts with \(S_3+S_4-S_1 S_2\).
Over \(H,F\) all three terms have order \(>2e\) and
are ordinary. We use
\begin{equation*}
\fitmath{.987\linewidth}{3X+W-B>2e,\qquad 4X>2e,\qquad
 m+(M-B)/2>2e ,}
\end{equation*}
together with the same strict bounds above \(M/2\),
by \(M>3e+I\) and \(B-\ell\le\max(I,e/2+I/4)\).
Here \(S_2\) has order at least \(m\) on the centre,
and at least \(\min(M/2,M-B)\) on \(Y_J\).
On \(Y_J\) it already suffices to use the ordinary
expansion. At the centre multiplication of the next
increment by \(S_2\) has order \(>M\).
Over \(D\) the trace reaches \(X_0\), the norm is
ordinary by \(2X>(M-A)/2\), and the source cube
cancels as in \eqref{calc:126c}. The remaining required inequalities
are
\(\min(4X+2W-A,\,4X+2W-B,\,5X+W,\,6X+W-e,\,8X)>M .\)
They follow on substituting \(M>3e+I,\ W\ge e+I\).
For degree six use \(\Gamma\ge W-B-e\). Thus only
the two refinements and the fourth term \(qN_H T_2\)
must be retained in addition to \eqref{calc:126c}. On \(Y_J\) all
supplements vanish since \(3Y_J+W>M,\ 4Y_J+B>M\),
the latter from \(M-2A+B-2r>0\). The two translations
of \eqref{calc:148a} apply, since \(X>0\), giving the centre quotient
\begin{equation}\label{calc:191k}
\fitmath{.86\linewidth}{\frac{K_E(\Phi,z_E)}{G_E(z_E,U_{\rm off})}
 = D(d)\,Q_\xi(\mathcal X_d)\,
    Q_\chi(\Tr_H\mathcal X_d)\,
     \psi_F(-qN_H\mathcal X_d)\,\psi_F(-qN_H Z).}
\end{equation}
Here \(U_{\rm off}\) denotes the formal offset.
Indeed before substitution the test refinement is at
\(U\) and the scalar refinement at
\(\Tr_H U+N_H T_1(x_*)\).
The term \(Z\) is ordinary for the test since
\(2(m+e-B)>M-B\), and its product with an argument
of order \(m\) is killed by \(2m+e>M\).
The error \(\epsilon\) is harmless by \eqref{calc:191j}.
The ground change is ordinary and deeper than \(2e\),
since \(m+e>2e\) and \(M-B>2e\); its products with
the retained arguments are killed. Finally the polar product
of \(\mathcal X_d,Z\) gains \(B\), hence order at least
\(2m+e>M\). The terms containing \(\epsilon\) are
killed by \eqref{calc:191j}. This proves \eqref{calc:191k}.

\proofstep{8}{The final norm and both trace norms}\hypertarget{proofstep:4736138}{}

For either \(q=0\) or a dominating scalar, let \(\alpha\) be an ordinary
coefficient of \(\kappa=\omega_{H/F}\), and write
\[
 v\alpha=-2B,\quad z=\beta+q,\quad
 p=\Tr_H c,\quad n=N_Hc,\quad
 Q=z^2+pz+n,\quad V_D=\alpha z/Q.
\]
At the zero test input use \(V_{D,0}=\alpha/(\beta+q)\).
The norm calculation is needed only for \(q\ne0\);
put \(\rho=2e+2B-M\) in that case.
The uniform norm identity is
\begin{equation}\label{calc:199d}
\fitmath{.86\linewidth}{N_H Z\equiv
       \alpha\mathcal X_d/d+E_2(V_D)\pmod{v>M}.}
\end{equation}
If \(\rho<0\), every term is killed: their deficits are
at most \(\rho\) and \(4B-M-I\le\rho-I\).
For \(\rho\ge0\) one has
\[
 B>I,\quad r=B-I/2,\quad\Gamma=I/2,\qquad
 B-I>\rho,\quad e-I>\rho.
\]
Choose
\(\rho/2<\eta<\min((B-I)/2,\ell)\).
This interval is nonempty since \(2\ell=B-I/2>\rho\).
Here the two towers are totally ramified.
Let \(a'\) be the ordinary coefficient of
\(\kappa_D=\kappa\circ N_D\) for the raw character;
then \(v a'=-A-r\).

Test \eqref{calc:127b} on
\(v y>(M-A-\eta)/2>Y_J\).
The replacement \(dT_2(y)\mapsto T_2(r_dy)\) is valid:
\(D_1-(A-B)\ge\ell>\eta\).
The trace of \(r_dy\) to \(D\) reaches \eqref{calc:131f}.
Keep both trace norms in \eqref{calc:148h}.
If \(d_H(q),d_H(1)\) represent the two quadratic norm
adjoints of \eqref{calc:130b}, their signed
linear contribution is
\[
 G=d_H(q)-d_H(1)r_d.
\]
Indeed inversion of \eqref{calc:127b} and \eqref{calc:148h} gives the two
ground phases
\(qN_HT_1(y)-N_HT_1(r_dy)\).
Their arguments have orders respectively
\(>(M+A+r-2B-\eta)/2\) and
\(>(A+r-2B-\eta)/2\), within the adjoint domains
\((M-B)/2,-B/2\), with margin
\((A+r-B-\eta)/2>0\), since \(\eta<B\) and
\(A+r-2B=e-B+I/2>0\).

Let \(\Delta\) represent the remaining norm to \(D\),
whose coefficient is \(\beta+N_{E/D}r_d\), and put
\(V_0=(M-A-r)/2=X+p'/2\).
The norm adjoint and raw duality give
\[
 \begin{gathered}
 v(\Delta/z_E)=V_0,\qquad
 v(\Delta^2/(a'z_E)-1)\ge\ell,\\
 v\big(x_b-(\Delta+G)/z_E\big)\ge V_0+\eta/2,\qquad
 v(G/z_E)\ge V_0+(A+r-2B)/2 .
 \end{gathered}
\]
The coefficient for the first adjoint has conductor-one
height \(4(M-A)>8\ell\); its domain contains the tested
ideal. The minor at order \(V_0\) begins at
\(2V_0+\Gamma\), and its norm at
\(4V_0+2\Gamma=M-\rho\).
The substitution error gains at least \(\eta\) on the minor,
hence \(\min(2\eta,B+\eta)>\rho\) on its norm.
Replacing that norm by a square costs a gain \(B>\rho\);
replacing the square by the minor of the square costs
order at least \(4V_0+e>M\).

Equations \eqref{calc:130b}--\eqref{calc:130c}
and \eqref{calc:191i} give
\[
 G^2\equiv\alpha(q+d)
       \pmod{v\ge-M-2B+\min(B,e-\ell)}.
\]
Together with the square estimate for \(\Delta\), this
replaces the squared argument by
\((a'z_E+\alpha(q+d))/z_E^2\).
Its error in the minor has gain at least
\[
 \min(\Gamma+2\ell,W-B+\ell)
       =\min(B,e+I/2)>I+\rho
\]
over \(4V_0\); here \(B,e-\ell\ge\ell\).

On \(v x>r-\eta\), expand \(\kappa_D(1+x)\).
Its ground trace is ordinary since \(A+r-\eta>B\).
The second minor is ordinary since \(2\eta<B-I\);
the fourth and third terms are killed by
\(4(r-\eta)>2B\) and \(3(r-\eta)+A>2B\).
Consequently
\[
 \psi_D(a'x)=\psi_F\big(\alpha\Tr_Dx
                                      +\alpha E_2(x)\big).
\]
Apply \eqref{calc:131f} and the representative estimate in \eqref{calc:191g}.
The tested ideal lies in both domains since \(\eta<\ell<e/2\),
and raw duality gives
\[
 v(a'-\alpha-d_1r_\alpha)\ge-A-r+\eta.
\]
Thus the squared argument reduces to
\[
       d_1r_\alpha/z_E+\alpha z/z_E^2.
\]
Indeed \(z_E+q+d=z+2d\), and the doubled term gains \(e\).
The other discarded term is
\((a'-\alpha-d_1r_\alpha)/z_E\), a convergent sum of products
from \(D,H\) of individual orders at least \(2V_0+\eta\).
Both retained terms have expansions of the same kind with
orders at least \(2V_0\). For such sums the second minor gains
\(I\) and its polar gains \(A\), by \eqref{calc:139c} and the
trace of the product. Thus the pure error has order at least
\(4V_0+I+2\eta>M\), and all polars have order at least
\(4V_0+A>M\), since \(4V_0+I+\rho=M\).
The doubled term is also invisible since \(e>I+\rho\).
The first minor is \(\alpha\mathcal X_d/d\), by the
relative norm calculation in \eqref{calc:191g} and \eqref{calc:191f}.
For the second, \(z_E^2-Q=z_E(c-\bar c)\) has relative
order at least \(B>I+\rho\), so its minor is \(E_2(V_D)\)
at this precision.
This proves \eqref{calc:199d} at both test inputs.

In the subrange \(u<I\), \(vE_2(V_D)-M\ge M-4B+I>0\).
The same calculation then gives the simpler identity
\begin{equation}\label{eq:calculation-81}
\fitmath{.86\linewidth}{N_H Z\equiv\alpha\mathcal X_d/d
                                      \pmod{v>M}.}
\end{equation}

\proofstep{9}{The two compact units and the common reference}\hypertarget{proofstep:4740497}{} 

We use \eqref{calc:170a} over the current ground
field, without cubing, and indicate compact quantities
by a star. Remove the test in its genuine compact
source. For \(3j\le b<4j\), the first inequality in
\eqref{calc:154b} holds since \(A>u\);
for \(b>4j\) use the common coefficient.
The inverse-coefficient estimate of \eqref{calc:170b} holds in both
orientations because \(A>B\), while even powers gain
\(B\). Thus the actual and formal test quotients are one.

Let \(V_*\) be \(V_D\) with \(\beta\) replaced by \(\gamma\).
When \(q=0\), its order is at least \(D_0-2B\ge m_0\),
and \eqref{calc:199c} gives exactly the
second condition of \eqref{calc:154b}. For a dominating scalar,
\(vV_*=M-2B\ge m_0\). The scalar norm is ordinary,
but its second minor is retained:
\[
 \Gamma(1+V_*)=
     \psi_{D_*}((\gamma+q)V_*)\,
                         \psi_F(qe_{2,D_*/F}(V_*)).
\]
Indeed \(M>3e+I\ge3B\) makes the trace and second minor
ordinary and kills the third and fourth norm terms.
This is the only additional factor in the differential.

When \(q\ne0\), use the reducible reference at the zero
test input as in \eqref{calc:183i}.
The normalized ground integrals at \(q+\alpha,q\) agree,
since \(\kappa\) is ordinary on their residual grade.
At \(V_{*,0}=\alpha/(\gamma+q)\), \eqref{calc:199c} gives the same
retained second minor in the compact reference.
The character \(\kappa\) kills this scalar norm because
\(M-2B+A>2B\) and \(2(M-2B)>2B\).
All other trace phases cancel as in \eqref{calc:183i}.
When \(b>4j\), both extra phases are one since \(M>4B\).

The arithmetic and genuine compact minors agree through
order \(M\):
\[
 e_{2,D_*/F}(V_*)\equiv E_2(V_D)\pmod{v>M},
\]
also at the zero input. The weighted companion matrices
differ to relative order at least \(m_0\), and
\(2(M-2B)+m_0>M\). We apply this bound to the coefficients
of the determinant, using the same convergent inverse
expansion as in \eqref{calc:191c}.
The extra compact factor after dividing the two inputs is
therefore
\(\psi_F(-q(E_2(V_D)-E_2(V_{D,0})))\).

The remaining compact test denominator is
\(\xi(V_{P_*})\kappa(G_{P_*}\ell_{P_*})\).
On the arithmetic side the zero input is precisely
the reducible reference by induction, and its formal
factor removes \(\kappa(G_P)\) by \eqref{calc:165g}.
In the absence of a scalar use \eqref{calc:170a} itself;
then the two \(G\)'s agree because \(P_*(0)=P(0)\).

To spell out the remaining comparison, write
\begin{equation*}
\fitmath{.987\linewidth}{C(d)=Q_\xi(\mathcal X_d)\,
         Q_\chi(\Tr_H\mathcal X_d)
                                \psi_F(-qN_H\mathcal X_d).}
\end{equation*}
By norm transitivity this equals
\begin{equation*}
\fitmath{.987\linewidth}{\frac{\psi_H(d\mathcal X_d)}
             {\xi(1+\mathcal X_d)\,
                          \chi(N_H(1+\mathcal X_d))}.}
\end{equation*}
Indeed \(N_H\mathcal X_d\) is ordinary by \(2m>M/2\)
and its product with the trace is killed by \(3m>M\).
We use \eqref{calc:191h} in \eqref{calc:170c}--\eqref{calc:170e}, with \(P_N=P_*\) and
the indicated change of reference. The constant
\(\psi_F(-2a)\) cancels against the numerator above
and the divisor below. The remaining compact multiplier over the formal expression
is \(D(d)C(d)\kappa(\ell_{P_*}/\ell_P)^{-1}\), together
with the additional compact phase just displayed.
Here \(D(d)C(d)\) is divided by its zero-input value
when \(q\ne0\), with \(c=0,\xi=1\) there. When \(q=0\)
the lower divisor \(X^2\) has no supplements, and the
upper ground multiple is unchanged by the determinant
identity. The arithmetic multiplier in the same notation
is \(D(d) C(d)\psi_F(-qN_H Z)\) by \eqref{calc:191k}, with the
same convention of dividing all three factors by their
zero-input values in the scalar case. In this use of
\eqref{calc:170d} the formal comparison is just \eqref{calc:108f}--\eqref{calc:109i}.
All actual supplements have already been separated
in \eqref{calc:191k}.

It remains to prove
\begin{equation}\label{calc:191m}
\fitmath{.86\linewidth}{\kappa(\ell_{P_*}/\ell_P)
    =\begin{cases}
         1 & q=0,\\
         \psi_F\!\left(q\big(N_H Z-N_H Z_0-E_2(V_D)+E_2(V_{D,0})\big)\right) & q\ne0 ,
      \end{cases}}
\end{equation}
where the subscript \(0\) denotes the zero test input.
This form keeps the two second minors on their respective
sides until they cancel by \eqref{calc:199d}.
We use the scaled basis of \eqref{calc:154c}, so that projecting a
polynomial to its constant coefficient preserves weighted
lower bounds, taking \(c\) of weight \(-t\).
All divisions by the normalizing factors in \eqref{calc:170a} have
a unique dominant monomial, including division by \(c^4\)
above. If \(m>2B\) the change of constant has order
\(>2B\) by \eqref{calc:191f}'s weighted estimate, and the asserted
phase is one by \eqref{calc:191j} and the \(\rho<0\) case of \eqref{calc:199d}.

Suppose \(m\le2B\), and put \(0\le\rho=2B-m\le u\),
now also allowing \(q=0\). Then \(B>I+\rho\) and
\(e>I+\rho\); the middle coefficient must be kept.
Put \(p=\Tr_H c,\ n=N_H c\).
In the scaled quadratic algebra
\begin{equation*}
\fitmath{.987\linewidth}{P(-d)\equiv B_0+T(q^2-n)+(q^2-n)^2
                         \pmod{\operatorname{wt}>-4M+\rho}.}
\end{equation*}
Indeed \(d^2=q^2-n+(2q+p)c\) with the last term
gaining at least \(B>\rho\), while \(P-P_2(X^2)\)
gains at least \(e>\rho\). Thus
\begin{equation*}
\fitmath{.987\linewidth}{J_d=\frac{a(q^2-n)+L}{B_0+T(q^2-n)+(q^2-n)^2},\qquad
 \mathcal X_d\equiv dJ_d\pmod{\operatorname{wt}>2B}.}
\end{equation*}
For the last formula use the gain
\(\min(e,2(e-I)-u)>u\) of the \(h_2\) term
above \(m\). In the scalar case let \(J_q\) denote
the same expression with \(n=0\).

The normalized \(V_P/G_P\) is a ground unit through
order \(\rho\), by the preceding polynomial approximation
and \(c^4\equiv n^2\) to relative order \(B\) above.
Its inverse coefficient therefore has scaled order \(>\rho\).
In projecting the difference to order \(2B=m+\rho\)
we can ignore that inverse coefficient against either
displacement. Also \(c=p-n/c\), so the constant
part of \(c J_d\) has order at least \(m+B>2B\).
Dividing by the original constant gives
\begin{equation*}
\fitmath{.987\linewidth}{\ell_{P_*}/\ell_P-1\equiv
       \begin{cases}
        0 & q=0,\\
        q(J_d-J_q)& q\ne0
       \end{cases}
                                    \pmod{v>2B}.}
\end{equation*}
In the second case the increment is ordinary for \(\kappa\)
since \(m>B\), and \(v d=v q=-M\).
Thus its value is \(\psi_F(\alpha q(J_d-J_q))\),
precisely \eqref{calc:191m} by \eqref{calc:199d}. This completes the signed
comparison for ramified induced tests.

With \(0<I<e\) and \(B\le e\), after the genuine displacement
has been specified, the estimates
above use only \(D_0>3e+I\), the source trace gains \(I,e\),
and \(v_F(2)\ge e\); they use no lower bound on \(u=4e-D_0\).
This is the portion used with \(e\) replaced by \(C\) below.

The scalar moves and rechoice of presentation are valid
by \eqref{calc:137b}: the relative Swan exceeds \(12e\), so after
a lower twist the relative inducing field still has break
\(4e\) and \eqref{calc:134b} gives that break on the compact side.
All inequalities of \eqref{calc:191a} are homogeneous under the
odd tame extension in Proposition~\ref{calcs:D3.40}. Hence \eqref{calc:182a}--\eqref{calc:182c} give
the same assertion for every primitive test and its
translates. Together with Proposition~\ref{calcs:D2.16} this proves all the
signed tests in \eqref{calc:191a}. In particular this includes the strip
\begin{equation}\label{calc:191n}
\fitmath{.86\linewidth}{b'=4e,\quad
          \max(16e-2i,\ 12e+2i)<s<16e.}
\end{equation}
\end{proof}

\begin{proposition}[A test interval at maximal first break]\label{calcs:D4.4}
Let \(s>12e\) be odd and let the strict pair have first break
\(2e\). Let \(l\) be its least arithmetic relative inducing
break. For a primitive relative block take \(l=(s-4e)/3\),
the inducing break after odd tame restriction divided by the
tame index. Put \(A=e+l/4\), \(D_0=s/4\), and \(u=2A-D_0>0\).
After the scalar moves of \eqref{calc:149a}, the signed comparison
holds for a quadratic core of depth \(t\) in either of the
following cases.
\begin{equation}\label{calc:192a}
\fitmath{.86\linewidth}{{\begin{aligned}
 &q=0,\qquad |t-D_0|>u,\\
 \text{or}\qquad &q\ne0,\qquad h>D_0+u,\qquad h>\max(t,D_0).
 \end{aligned}}}
\end{equation}
In the second case the scalar dominates both depths and
no additional gap between the scalar and the test is required.
\end{proposition}
\begin{proof}
Use the strict pair of Proposition~\ref{calcs:D2.16} and put \(f=l/4\) and
\(V=D_0-e-3f\). For a primitive relative block the residual
closed interval for the core in the first case
is exactly
\((s-4e)/3\ \le t\le\ 2e+(s-4e)/6 .\)
In particular this treats the full range of levels \(s>12e\)
for the indicated tests of the primitive relative blocks
with maximal compact relative break. In an induced relative
block with \(s-4e>3l\), \eqref{calc:134b} identifies \(l\) with
the compact break.

By Propositions~\ref{calcs:D3.50} and~\ref{calcs:D4.1} we may work over a common odd tame field
making both the relative block and the test induced.
The signed descent uses \eqref{calc:182b}--\eqref{calc:182c} in the two
orientations as proved in \eqref{calc:189e}. An existing least
inducing break scales as stated. Indeed in the strict
case \(S>3l\) the scaled break follows from the scaled
inducing presentation and \eqref{calc:134b}, since any smaller
one would give a different compact break. When \(S=3l\)
use \eqref{calc:140b} to exclude such a smaller break. For a
primitive block the cubic calculation Proposition~\ref{calcs:D1.52} first gives
this equality and \eqref{calc:140b} applies again. Lower scalar
moves preserve the inducing fields since twisting is
invertible and commutes with induction, and the
rank-two core Swan is unchanged.

We now use the intrinsic ground scale after this extension,
keeping letters for the scaled parameters. Thus \(e\)
is the absolute index here and \(l\) an integral break.
By the least-break bound \(V\ge0\), and
\begin{equation*}
\fitmath{.987\linewidth}{V+u=e-f,\quad e/2<f<e,\quad
       3f+V>2e,\quad S=s-4e=12f+4V,\quad 3l\le S<4l .}
\end{equation*}
Indeed \(D_0>3e\) and \(D_0<2A\) give \(f>e/2\),
and \(V\ge0,\ u>0\) give \(f<e\), hence \(l\) is odd.
Write \(D/R/F\) for the arithmetic tower of breaks \(l,2e\)
in that order from the top, \(w=4A\), and use
\(\partial=4v_F\), or \(v=v_F\) in ground orders. Let
\(\beta\) be a true raw coefficient on the arithmetic line
\(\theta\) over \(D\). By \eqref{calc:149b} over \(R\), take the
compact quartic from Proposition~\ref{calcs:D2.16} at \(\gamma\) with relative
polynomial \(X^2-(p+\delta_R)X+n_R\), where the arithmetic
one is \(X^2-pX+n_R\) and \(v_R\delta_R=-2e-l\).
In \eqref{calc:161c} with \(\mathcal H=P_N-P\) the constant term
is then zero and the excesses in ground orders satisfy
\begin{equation}\label{calc:192b}
\fitmath{.86\linewidth}{\big(v h_m+(4-m)D_0\big)_{m=1}^3
                    \ge (A+V,\ 2f+2V,\ A+V).}
\end{equation}
We use \(v_Rp=(-s+l)/2=-2e-4f-2V\), the trace gain \(e\)
and \(V<e\). In particular the compact relative break
is at least \(l\), by the relative trace bound as in \eqref{calc:151c}.

\proofstep{1}{Scalar lists outside the critical interval}\hypertarget{proofstep:4752334}{} 

We use the notation \(H,j,b,t,B,d,z_E,M,\lambda\) of \eqref{calc:186a}:
\(H/F\) induces the test, of least break \(j=2B\),
with true coefficient \(c\) for the line of Swan \(b-j\),
\(t=b/2\ge3B,\ d=c+q,\ M=\max(D_0,-v d),\ \lambda=M+v d\). Set
\(\sigma=M-D_0,\qquad g=\sigma+\lambda=|D_0+v d|>u .\)
Normalize \(Q(X)=N_{H/F}(X+d)\) by its dominant monomial.
Its two nonconstant terms in the single variable \(X\)
or \(1/X\) have orders at least \(g,2g\), respectively,
in the weighted valuation \(v X=-D_0\).
At \(\gamma\) first use the exact linear term as a unit
on its scalar line. This leaves a unit of order at least
\(2g\) above one. Put \(n_0=4u+2\), an odd integer since
\(4u=8e+2l-s\) is odd. All odd grades from \(n_0\) are
supplied by scalar lines of gap \(>u\). Every grade
\(n\equiv2\bmod4,\ n\ge8g\) uses \eqref{calc:107q} with
\(n_0,n-n_0\) since \(4g\ge n_0\). We use ground units
and \eqref{calc:107p} for the other grades and exact remainder.
Restore the dominant monomial. Thus in \eqref{calc:167a} we have
a list \(F_0\) every nonzero shift of which has gap \(>u\),
and \(\operatorname{wt}J>u\) in ground orders. Any scalar
divisor \((X+q)^2\) is admissible as well.

For the source scalar identities use Proposition~\ref{calc:131} with
\(G=4e,\ K_0=l,\ H_0=2e+l\), as in \eqref{calc:187b}--\eqref{calc:187c}.
The first gain of \eqref{calc:131c} is \(4e\) and the second gain
in \eqref{calc:131c}--\eqref{calc:131d} is \(w\), by the same basis proof.
At a shift \(t'\) of height \(h'\) put \(N=\max(s,4h')\).
For \(N=s\) use the grades
\begin{equation*}
\fitmath{.987\linewidth}{(I_s,L_s,J_s,L'_s)=
    (6f+2V+1/2,\ 2f+2V+1/2,\ 4f+2V+1,\ 4f+2V).}
\end{equation*}
For \(N=4h'>s\) use
\begin{equation*}
\fitmath{.987\linewidth}{(2h'-2e+1,\ 2h'-2e-4f,\ 
             2h'-2A+1/2,\ 2h'-2A+1/2).}
\end{equation*}
In the lower row of heights \(h'<D_0-u=4f+2V\),
and above \(h'>D_0+u=2A\).
Consequently \(2L\ge J\), the three grades
\(L+w,2L+G,4L\) exceed \(2h'\), and
\begin{equation*}
\fitmath{.987\linewidth}{4L+w>N,\quad 2L+L'+w>N,\quad 3L+w+G>N,\quad
             2L+2L'+G>N,\qquad 4L'>4h' .}
\end{equation*}
For the first two bounds in this display the lower margins
are \(4V+2,2V+1\), and the upper margins are
\(4(h'-D_0+V),2(h'-D_0+V)+1/2\).
The ordinary bounds at \(I_N\) are strict.
This gives \eqref{calc:122c}--\eqref{calc:122f}. On \(J_{4h'}\) the
second-minor substitution has margin one as in \eqref{calc:187a},
so the relative gain on \(d(t')-r_{t'}d_1\) is at least
\((l+1)/2\). The norm gains four times this by
\(4e\ge l+1\) and \(w\ge3(l+1)/2\).
The two margins of \eqref{calc:122h} are
\begin{equation*}
\fitmath{.987\linewidth}{N-3h'-2e-(l-1)/2,\qquad
 2N-6h'-2e-(3l-1)/2,}
\end{equation*}
both positive on the allowed lines. By \eqref{calc:192b},
\(X_{t'}=\mathcal H(-t')/P(-t')\) has order \(>2e\)
and \(>h'/2\), adding \(m(D_0-h')\) or
\((4-m)(h'-D_0)\) to the corresponding degree.
Thus the scalar identities of \eqref{calc:168b} hold on the chosen
list without any odd power at this step.

For the two errors in \eqref{calc:167b}, use \eqref{calc:192b} and the compact
derivative gain \(\ge A\). For the derivative this gives
\(\min(A,2f+2V)+\operatorname{wt}J\), and for the value
use \(2f+2V+\operatorname{wt}J\). These estimates suffice
regardless of the order of \(u,V\):
\begin{equation*}
\fitmath{.987\linewidth}{\begin{aligned}
 s/4-A&=2f+V,\\
 -D_0+(2f+2V)+\min(A,2f+2V)+u&\ge0 .
 \end{aligned}}
\end{equation*}
The norm polynomial \(N_D(d_1)X^2\) also has excess
at least \(2f+2V\), since \(v d_1\ge-e/2-f\) by
\eqref{calc:131f}. For the formal character, the two odd-line bounds
at grade \(n\), also for changes of that grade, are
\(-s+n+2L_s+G=n-8f+1\); the upper translation is valid
since \(L_s+4h'-s\ge L_{4h'}\) for all integral
\(h'>D_0\). The ground restriction kills units of order
\(>2f\). Hence \eqref{calc:107q} gives formal agreement at the
indicated value error. The logarithmic derivative precision
exceeds \(e\) since \(2f>e\), sufficient for \eqref{calc:125c}.
This proves the transfer \eqref{calc:167b}--\eqref{calc:170e} on the specified
list, using square scaling only for the formal identities.

\proofstep{2}{Bounds on the stationary centre}\hypertarget{proofstep:4756581}{} 

We use \(E=D\otimes_F H\), \(T_m=e_{m,E/H}\) and
\begin{equation*}
\fitmath{.987\linewidth}{\begin{gathered}
 r=B/2\ (B<e),\quad 0\le r\le e/2\ (B=e),\qquad
 2\ell=r,\quad W=A+\ell,\quad\Gamma=e+r-B,\\
 X=(M-A-f)/2=(f+V+\sigma)/2,\quad
 Y=(M-W)/2,\quad Z_*=M-W-X,\quad p'=f-r>0 .
 \end{gathered}}
\end{equation*}
Here \(r<f\) and \(2f-r\ge\Gamma\).
We use \(x_*,x_a,x_b\) as in \eqref{calc:186f}, with \(a\) there
replaced in all valuation parameters by \(e\). Then
\begin{equation}\label{calc:192c}
\fitmath{.86\linewidth}{\begin{gathered}
 v x_*,Y\ge X'=X+\min(p',\lambda)/2,\qquad
             v(x_*-x_b)\ge X+p'/2,\\
 v(x_*-x_a)\ge X+p'/2\quad(B<e).
 \end{gathered}}
\end{equation}
The first inequality uses the three margins
\(p',\lambda,A+f-2B\) of \eqref{calc:127b}. The last margin
is absent at \(\lambda>0\) and positive otherwise.
For the second, test \eqref{calc:127b} on \(v y>(M-A)/2\).
At \(B<e\) the substitution of \eqref{calc:127d} gains
\(2\Gamma=2e-B>A-B\); at \(B=e\), \eqref{calc:127g}
gains \(\min(r+\min(f,e-r),2f-r)\ge f=A-B\).
The rest of \eqref{calc:186f} is unchanged, including the two
representatives \(d_H(1),d_H(q)\) since \(A>B\).
For the last inequality \(A+f-2B\ge p'\) follows
from \(f>e/2,\ r=B/2\).

As in \eqref{calc:186g} the first trace has order \(>(M-B)/2\)
and the second minor has order at least \(2X+f=M-A\)
at the centre and on \(v y\ge Y\).
Indeed for \(x_b\) use the product gain \(e\),
retained at \(B<e\) by \(2\Gamma\ge e\) in \eqref{calc:127d};
the pure error gains \(p'+\Gamma=A-B\) and the polar
gains \(W-B\). On \(Y\) use \(2Y+\Gamma\ge M-A\).
Thus the second minor is ordinary for the test by
\(2(M-A)-t+B\ge g-u+B>0\), and exceeds \(M/2\)
when a scalar is present.

Here are the remaining estimates in \eqref{calc:126c}. Write
\(b_0=\min(p',\lambda)\). We have
\(8X'-M=-u+2V+3\sigma+4b_0>0 .\)
For \(\sigma>0\) use \(\sigma=g>u\), and for
\(\lambda>0\) use \(\lambda=g>u\) and
\(4p'+2V-u\ge5f+3V-3e>0\) by \(3f+V>2e\).
The trace to \(D\) reaches \(L_s\) since \(X'>(f+V)/2\),
using rounding in quartic grades. Also
\begin{equation*}
\fitmath{.987\linewidth}{\begin{gathered}
 2X'>(M-A)/2,\qquad 3X'+W-B>(M-B)/2,\\
 4X'+2W-A>M,\qquad 4X'+2W-B>M,\qquad
 5X'+W>M,\qquad 6X'+W-f>M .
 \end{gathered}}
\end{equation*}
For example the first and last margins are
\((V+\sigma)/2+b_0\) and \(2(V+\sigma)+3b_0+\ell\).
We use \(\Gamma\ge W-B-f,\ 2(W-B)\ge W-f\) for the
sixth coefficient. On \(Y\), \(3Y+W>M\) and
\(4Y+B+\lambda-M=g-u+B-r>0\).
Consequently the two translations of \eqref{calc:148a} give
\eqref{calc:169e} without any further scalar or test factor.

\proofstep{3}{Norm, cube, and both actual references}\hypertarget{proofstep:4759226}{} 

In the fourth norm the gain required above \(4X\) is
\begin{equation*}
\fitmath{.987\linewidth}{D_*=M-\lambda-B-4X
                       =2f-2r+(2r-B)+u-g .}
\end{equation*}
In particular \(2p'>D_*\) by \(2r\le B\).
The other gains \(W-B,\ p'+\Gamma=A-B\)
are strictly sufficient, since \(D_*=A-B-V-g\).
Thus at \(B<e\) one can substitute \(x_a\) directly,
using also \(2\Gamma=2e-B>D_*\) for the norm
of \(r_d\). At \(B=e\) first use \(x_b\).
As in \eqref{calc:173a}, the change \(x_b/x_a-1\) is a sum
of products from \(D,H\) of constituent orders
\(\ge(2f-e)/2\). Here \(d_1\) has its exact order
\(-e/2-f\) by evaluating \eqref{calc:131f} at quartic grade
\(-2e\) as in \eqref{calc:166e}, since \(l>2e\).
The odd changes gain \(W-B\), the second gains \(e\)
above twice the indicated bound, and the pure fourth
gains \(4f-2e>D_*\), since \(3f+V>2e\).
The estimate of \eqref{calc:127f} for the norm has precision
at least \(\min(f,e,2(e-r))=f>D_*\).
Thus the fourth norm gives the ground-list value by
\eqref{calc:167c} at \(N_D(d_1)X^2\).

For the cube the needed gain is
\((A+3f-r-M)/2=(p'-V-\sigma)/2 .\)
The error \(p'/2\) suffices even at equality because then
\(\lambda>0\) gives \(X'>X\) on both arguments.
If \(B=e\), substitute \(x_b\) and use the product
trace gain \(A+B\), since \(3X+A+B-M>0\).
At \(B<e\) substitute \(x_a\), with the square
approximation gaining \(\Gamma>p'/2\).
Projection as in \eqref{calc:169a} has precision \(e\) by the
logarithmic derivative estimate above, \(\Gamma+r=e\)
for \(B<e\), and the trace gain \(B=e\) otherwise.
As \(D_0+e>A+3f\), this proves the equality of cubic
phases, hence both identities of \eqref{calc:169a}.

Finally the enhanced differential in \eqref{calc:154a} applies
for \(3j\le b<4j\) since \(H_*\le4e-D_0<e\);
for \(b>4j\) use the common coefficient.
The projected inverse coefficients satisfy \eqref{calc:170b} since
both quartic odd gains exceed \(B\).
The full test displacement is ordinary and the change
of the constant projection is killed by \(\kappa\).
Indeed \eqref{calc:192b} gains \(mg\) below and \((4-m)g\) above,
so every changed term has order \(>2e\) and \(>t/2\),
also \(>h/2\) when a scalar dominates. In the scalar
case use expansion at \(q\), for which each power of
\(c/q\) has positive order. Integral reduction in the
scaled quadratic basis preserves these bounds.
Thus \eqref{calc:170c}--\eqref{calc:170e} give the signed comparison with the
square of the translated quartic root below and the
fourth power of the test root above, as claimed.
\end{proof}

\begin{proposition}[Nearby dominating scalars at maximal first break]\label{calcs:D4.5}
Keep the hypotheses and notation of \eqref{calc:192a}.
The signed comparison also holds for a dominating scalar with
\begin{equation}\label{calc:192d}
\fitmath{.86\linewidth}{{M=h=D_0+\sigma,\quad 0<\sigma\le u,\quad
           T=h-t>2\varepsilon,\qquad
                   \varepsilon=u-\sigma=2A-M .}}
\end{equation}
\end{proposition}
\begin{proof}
We retain the entire scalar character of a fourth norm
and use ordinary precision only on the quotient of two
such characters.

\proofstep{1}{The normalized list and reference}\hypertarget{proofstep:4762657}{} 

Work over the same odd tame field as in \eqref{calc:192a}.
We use the reducible reference of \eqref{calc:183i}, dividing through by
the value at \(c=0,\xi=1\) on the same test field.
The compact change from the square of the translated source
standard root to this reference is
\(\kappa(P_N(-q))^{-1}\). Indeed for the quadratic coefficient
\(\alpha\) at height \(j\) the increment
\(\alpha/(\gamma+q)\) has order \(M-j\ge M-2e\).
It is ordinary in the enhanced source since
\(M-2e>(D_0-e)/2\), and in the scalar norm by
\(2(M-2e)+e>M,\ M-2e+A>M/2\).
Its norm increment is killed by \(\kappa\); the two additive
terms cancel as in \eqref{calc:186a}. For either parity of the height
the scalar Tate shells at \((\chi\kappa,q+\alpha)\)
and \((\chi,q)\) agree by the calculation between
\eqref{calc:106j} and \eqref{calc:106k}, since \(h>j\). Consequently only the normalized
test constant projection is tested by \(\kappa\).
The arithmetic change uses the zero-line identity \eqref{calc:165g}
as in the last paragraph of Proposition~\ref{calcs:D3.42}. Both calculations use
the source unit
\begin{equation*}
\fitmath{.987\linewidth}{\mathcal U(X)=1+\frac{\Tr c}{X+q}
                            +\frac{N c}{(X+q)^2}.}
\end{equation*}
Its constant at \(X=0\) is a ground principal unit.
After dividing by this constant the linear term in \(X/q\)
has weight at least \(T+\sigma>u\) and all higher terms
have weight \(\ge T+2\sigma>2u\). Take out the linear
unit exactly. The remainder therefore has weight \(>2u\)
above one. Here \(4u\) is odd, so in quartic grades a
grade congruent to two modulo four strictly above \(8u\)
is at least \(8u+4\). The construction in \eqref{calc:192a} now
gives a list at \(\mathcal U(\gamma)\) using only shifts
of gap \(>u\), with \(\operatorname{wt}J>u\). In particular
there is no need to evaluate any individual scalar endpoint
at \(q\).

Write \(X_y=\mathcal H(-y)/P(-y)\). The three terms
of \eqref{calc:192b}, evaluated at \(q\) or \(d=q+c\), give
\begin{equation}\label{calc:192e}
\fitmath{.86\linewidth}{v X_q,\ v X_d\ge 2f+2V+2\sigma=4X,\qquad
                     v(X_d-X_q)\ge4X+T .}
\end{equation}
Indeed the only possible competitor is degree three,
of order \(\ge A+V+\sigma\), and the difference of these
bounds is \(u-\sigma\). Expand in \(c/q\) for the last
inequality. Now \(4X+T>2e,\ 8X-M=2V+2\sigma-\varepsilon\).
Thus the test change is ordinary for \(\xi\) since
\(8X>t\), and its normalized constant projection changes
trivially under \(\kappa\), by integral reduction after
division by the values at \(q\). For the scalar norm use
\((1+X_d)/(1+X_q)\). This ratio is ordinary even though
the separate arguments need not be. In the exponent after
taking its norm, the denominator costs order
\(\ge8X+T-M+B>0\) and the pure quadratic change is
deeper. Hence its contribution is precisely the linear
trace at \(X_d-X_q\). It follows that the list and
displacement cancellations of \eqref{calc:170e} apply to this
normalized expression.

\proofstep{2}{A larger residual lattice}\hypertarget{proofstep:4765696}{} 

Set \(x=x_*\), and denote the corresponding centre at
\(c=0,\xi=1\) by \(x_0\). We use \(X,Y,W,\Gamma\) as in
\eqref{calc:192c}, with \(\lambda=0\), and put
\begin{equation*}
\fitmath{.987\linewidth}{Y_-=Y-\varepsilon/4,\qquad
            Y_+=Y+\varepsilon/4 .}
\end{equation*}
Here \(Y_->X\) since \(2f-2\ell>\varepsilon\)
by \(2\ell\le e/2,\ f>e/2,\ u<e/2\).
Take the representative \(L=L_0+L_c\) of \eqref{calc:127b}.
Choose \(L_c\) to represent the additional second-minor
functional \(\psi_H(cT_2(y))\) on \(v y\ge Y_-\) and
also on \(v y>(M-A-T)/2\). These two ideals are nested.
On the first, additivity follows by
\(2Y_-+W-t=T-\varepsilon/2>0\), and on the second
by the polar gain \(W-B\). Thus by the proof of \eqref{calc:186h}
\begin{equation}\label{calc:192f}
\fitmath{.86\linewidth}{v(L_c-r_c(d_1-d_H(1)))\ge X-M+p'/2+T/2 .}
\end{equation}
Indeed test above \((M-A-T)/2\) where \(r_c y\) has
order \(>-A/2\); all second-minor, norm and trace
bounds of \eqref{calc:192c} for this phase are identical.
We use \(r_d=r_q+r_c\). The estimates \eqref{calc:127d} or \eqref{calc:127f}
persist by the trace gain in the quadratic norm.

It follows from \eqref{calc:192c}, \eqref{calc:192f} and the geometric expansion
of \(1/z_E\) that
\begin{equation*}
\fitmath{.987\linewidth}{v(x-x_0)\ge X+T/2,\qquad
            v(T_2(x)-T_2(x_0))\ge M-A+T/2>M/2 .}
\end{equation*}
For the last bound use \(x_b\) as in \eqref{calc:186f}.
Each changed constituent of the approximation gains
\(T/2\), with second-minor gain \(e\) by the same product
estimate as in \eqref{calc:186g}. For the pure error the gain above
\(2X\) is \(p'+\Gamma\ge f\), and on changing an
argument the polar gains \(W-B\ge f\) in addition to
the order gain \(T/2\). Since \(vT_2(x),vT_2(x_0)\ge M-A\),
the difference of their norms is killed against \(q\)
when \(B>\varepsilon/2\). For \(B\le\varepsilon/2\)
each term already vanishes: \(p'+\Gamma=A-B\ge e\)
and \(W-B\ge e\) give the improved bound
\(vT_2(x),vT_2(x_0)\ge2X+e>M/2\).

On the two centres and on \(v y\ge Y_-\), the actual
joint phase divided by the formal Gaussian is
\begin{equation}\label{calc:192g}
\fitmath{.86\linewidth}{{\displaystyle
 \psi_E(-z_E y^3/3)\,
 (\xi\chi_H)(1+T_4(y))^{-1}\,
              \psi_F(-qN_{H/F}T_2(y)) .}}
\end{equation}
We use the zero character input for the corresponding formula
at zero. We verify the domain in this identity. The first
trace bound holds by \eqref{calc:148d} at the centre; on \(Y_-\)
use \(W-B>\varepsilon/2\).
The second test minor is \(\xi\)-ordinary by
\(vT_2\ge M-A-\varepsilon/2\), since \(T>2\varepsilon\).
The source trace reaches \(L_s\) and its norm is ordinary
by \(\sigma>0\). The ground second coefficient has order
at least \(2X+e>M/2\), by the quadratic decomposition
through \(D\). The bounds for the higher terms in \eqref{calc:192a}
remain strict with \(X'=X\) except that \(4X>M/2\)
and \(8X>M\) can fail.

To prove \eqref{calc:192g}, factor \(1+T_4\) out of the test
norm and its full norm out of the scalar argument.
This retains the ground degree-eight term exactly.
In the ground fourth term keep \(N_H T_2\), of order
at least \(2(M-A)-\varepsilon=M-2\varepsilon>M/2\).
The mixed trace of \(T_1\bar T_3\) is killed by
\(4X+2W-B>M\). Multiplication of the removed ground
increment of order \(\ge\min(4X+B,8X)\) with the ground
trace and second minor is harmless by
\(5X+W>M,\ 6X+e>M,\ 8X-M\ge-\varepsilon\)
and the bounds just given. The product with \(N_H T_2\)
is killed as well since \(4X>2\varepsilon\).
In the test character \(1+T_4\) is ordinary by
\(8X>t\), and products with the lower terms are killed
as in \eqref{calc:126c}, using \(5X+W>M\) and
\(6X+\Gamma+B>M\). This proves \eqref{calc:192g}.

On \(v y>Y_+\) all three extra phases vanish since
\(3Y_-+W>M,\ 4Y_++B-M=B-r\ge0\),
and \(2(2Y_++\Gamma)-M=2(e-B)+r\ge0\).
The first inequality uses \(M-W>3\varepsilon/2\),
immediate from \(f>e/2,\ \ell\le e/4,\ u<e/2\).
Localization by this open ideal selects \(x\) modulo
\(v y\ge Y_-\). We use the two coordinates of \eqref{calc:148a}.
On the latter ideal the residual correction in \eqref{calc:192g}
is the same for \(c\) and zero, since
\(4Y_-+B-t=T-2\varepsilon+B-r>0\).
The centred formal integrands there are identical too:
the change of Gaussian is \(\psi_H(-cT_2(y))\) by the
test trace law, and the centring term is its inverse
by the choice of \(L_c\). Thus in the quotient of the
two actual to formal ratios only the values of \eqref{calc:192g}
at the two centres remain.

\proofstep{3}{Ordinary evaluation of the fourth norm ratio}\hypertarget{proofstep:4770236}{} 

The cubic comparison in \eqref{calc:192a} is strict by \(\sigma>0\)
and applies to the ratio, using projection on the
normalized list. For the fourth terms,
\begin{equation*}
\fitmath{.987\linewidth}{v(T_4(x)-T_4(x_0))\ge4X+
             \min(T/2+W-B,T+\Gamma,2T)>4X+\varepsilon .}
\end{equation*}
Expand the norm in the change by the odd and second
coefficient gains. The scalar character of the ratio
\((1+T_4(x))/(1+T_4(x_0))\) is therefore ordinary.
Dropping its denominator in the exponent costs positive
order since \(8X+\varepsilon-M=2V+2\sigma>0\).
Together with the ordinary test and the already canceled
second-minor norms this gives precisely
\(\psi_H(-d T_4(x)+q T_4(x_0)).\)
For the substitution in each norm the required gain
is \(A-B-V-\sigma\). The odd and second changes from
\(x_b\) have gains \(W-B,\ p'+\Gamma=A-B\), both
strict. For the pure fourth error \(x-x_b\) the gain
\(2p'=2f-2r\) falls short by at most \(\varepsilon\)
since \(2r\le B\). Its change gains an additional
\(\min(T/2+W-B,T+\Gamma,2T)>\varepsilon\)
by \eqref{calc:192f}, and the multiplier change gains \(T\).
Hence the pure term cancels as well. At \(B<e\) this
works directly for \(x_a\), as the omitted representatives
also have the required change bound. At \(B=e\) use
the strict substitution from \(x_b\) to \(x_a\) in \eqref{calc:192a},
which uses \(3f+V>2e\) and \(f>f-V-\sigma\).
Thus both supplements are exactly those on the normalized
ground list. Equation \eqref{calc:192e}, the test differential of
\eqref{calc:192a} and the reducible reference now give the signed
comparison throughout \eqref{calc:192d}.
\end{proof}

\subsection{The upper endpoint and equal increments}

\begin{proposition}[The closed upper endpoint at maximal first break]\label{calcs:D4.6}
In the setting of \eqref{calc:192a}, the signed comparison
holds at \(q=0\), \(t=D_0+u=2A\). Moreover, the scalar
condition of \eqref{calc:192d} can be weakened to
\[
 h-t>\max(\varepsilon,2\varepsilon-B),\qquad B=j/2.
\]
Consequently, a strict pair of first break \(2e\) satisfies
every primitive quadratic test and every scalar translate at
odd \(s\ge13e\).
\end{proposition}
\begin{proof}
At the upper endpoint of \eqref{calc:192a} we have \(b=w=4A\).
The residue calculation of \eqref{calc:173a} therefore applies for
arbitrary \(l\). To check the precision, we use the scale of
\eqref{calc:192a}, normalize the
residue character by absolute trace, and write
\(\phi(x)=(-1)^{\Tr_{k/\mathbf F_2}x}\).
We use the trace residues \(\tau_L\) and compatible
uniformizers of \eqref{calc:173a}, with \(\varpi=N_{D/F}\pi_D\),
\(n=N_{H/F}c,\ n_0=\overline{\varpi^w n}\).

The normalized polynomial \(Q/n\) has a linear term
of order \(\ge u+B>u\), which one removes on its own
scalar line. The next unit begins at order \(2u\) with
\(X^2/n\). We use one positive square of \(1+t_0/X\)
with \(t_0^2\) agreeing to leading order with
\(P_N(0)/n=P(0)/n\). This is possible by perfection,
and
\begin{equation*}
\fitmath{.987\linewidth}{h_0=-v t_0=4f+2V,\quad
 T_0=\overline{\varpi^{h_0}t_0},\quad
 b_0=\overline{\beta\pi_D^s},\qquad T_0^2=b_0^4/n_0 .}
\end{equation*}
The linear term of the square has order \(e+u>2u\).
After this match, continue by the construction of \eqref{calc:192a}
at orders \(>2u\), so \(\operatorname{wt}J>u\).
All previous formal and logarithmic derivative comparisons
hold. In the scalar calculation at \(h_0\), the inequalities
of \eqref{calc:192a} are strict except \(4L'_s=4h_0\). In particular
\(4L_s-2h_0=4V+2\), and the two margins at \eqref{calc:122h}
are \(2u+1/2,2V+6u+1/2\). The polynomial change is
ordinary as its minimum order is \(2e>h_0/2\).
In the one residue between \(L'_s=h_0\) and \(J_s=h_0+1\)
the added fourth norm gives \(\phi(T_0 y_0^4)\).
All mixed terms vanish by \eqref{calc:192a}, and \(J_{4h_0}\le h_0\).
The polar at this grade is \(\tau_D b_0\).
Translation by \(T_0^{1/4}/(\tau_D b_0)\) and squaring
the quotient now give precisely \eqref{calc:173c}, namely
\(\phi(\tau_D^{-4}/n_0).\)
The joint calculation uses \(M=2A,\ X=e/2\).
All estimates of \eqref{calc:192c} and the localization are strict:
in particular \(8X-M=2(e-f)>0\),
\(2X+f=M/2>(M-B)/2\), and \(4Y+B-M=B-r>0\).
There is no scalar. The cube is strict by \(u>0\).
For the fourth norm the required gain is \(D_*=2f-B\),
so only \(2p'=2f-2r\) can give equality. At \(B=e\)
one has \(2r<B\) by \eqref{calc:173e} since the two maximal-break
characters agree on the last grade. At \(B<e\) only
\(\psi_H(-cN_{E/H}(x_*-x_a))\) remains.

In this last case the identities \eqref{calc:173g} hold:
\(\tau_E=\tau_D\tau_{E/D}\) and
\(\tau_{E/D}^4=\tau_H\), choosing all uniformizers
through \(E\). Indeed the break of \(E/D\) is \(j\),
and on grade \(j\) the quartic norm induces the fourth
power since \(2j+4e>4j,\ w>3j\). This gives the
second identity by restriction of the quadratic character
as in \eqref{calc:173g}. Write \(D_1=L-d_1r_c\). Test \eqref{calc:127b}
at \(v y=A/2=w/8>Y\). The source term is killed by
\(M-D_0=u>0\), and the second-minor substitution is
strict since \(2\Gamma-(A-B)=e-f>0\).
For \(r_c y\) of order \(-A/2\), the trace to \(D\)
is strictly above \(-A/2\) and the trace to \(H\)
has positive order by \(A+r>2B\). Thus the remaining
phase in \eqref{calc:148h} is exactly
\(\psi_E(D_1y)=\psi_D(N_{E/D}(r_c y)).\)
As in \eqref{calc:173a}, let \(v_0=\overline{r_c\pi_E^{2w}}\),
so \(v_0^4=n_0\). The residue at grade \(-3w-j\)
of \(D_1\) is \(\sqrt{\tau_D}\,v_0/\tau_E\) by the
last identity. Since \(z_E/c\) is principal, the residue
of \(x_*-x_a\) at grade \(w-j\) is
\(\sqrt{\tau_D}/(\tau_E v_0)\). The pure fourth phase
is therefore
\begin{equation*}
\fitmath{.987\linewidth}{\phi\left(\frac{\tau_H\tau_D^2}{\tau_E^4v_0^2}\right)
                       =\phi(\tau_D^{-4}/n_0)}
\end{equation*}
by squaring inside the absolute trace. This supplies
the repeated scalar sign when \(B<e\).

Finally in \(\mathcal H(-c)/c^4\) the degree-two and
degree-three terms have orders \(\ge2e\) and the linear
term has order \(>2e\), all above \(t/2\).
The degree-three term has zero constant projection in
\(1,c^{-1}\). The degree-two term gives \(-h_2/n\)
there, of order \(2e\), and is seen only at \(B=e\).
In \eqref{calc:192b} the leading residue of \(h_2\) is that of
\(N_{R/F}\delta_R\), since the mixed trace gains
\(e-V>0\). Thus
\(\overline{\varpi^{2e+l}h_2}=\tau_R^2/\tau_D^4\)
by the quadratic last-grade pairing of \eqref{calc:185d}.
At maximal break \(\tau_H=\tau_R\) in this pairing,
and the resulting quadratic character is
\(\phi(\tau_D^{-4}/n_0)\), giving exactly the repeated
scalar sign instead. This accounts for the only new
factor in either case. All other cancellations and
the references are those of \eqref{calc:192a}.

\proofstep{1}{Sharper scalar bounds and primitive tests}\hypertarget{proofstep:4777178}{} 

One can replace the strict bound in \eqref{calc:192d} by
\begin{equation}\label{calc:192i}
\fitmath{.86\linewidth}{{\,T>\max(\varepsilon,2\varepsilon-B)\,}.}
\end{equation}
We give the changes to the proof. The two coefficient
bounds at \(q\) for the normalized list are \(T+B,2T\),
both \(>2\varepsilon\). Thus the same linear extraction
and the same list work. In \eqref{calc:192e} we have the sharper
\(v(X_d-X_q)\ge4X+\min(2T,T+\varepsilon)>2e .\)
Indeed after dividing numerator and denominator by the fourth
power of the argument, the even reciprocal powers change
with gain at least \(\min(2T,T+e)\). The two odd terms
in the numerator have order at least \(4X+\varepsilon\)
before taking differences, and the odd coefficients in
the normalized denominator gain at least \(A+\sigma\).
We use \(2e-4X=2\varepsilon\). The test change is ordinary
by \(8X>t\), and the scalar quotient and constant projection
are handled as in \eqref{calc:192e}.

In the residual calculation put
\begin{equation*}
\fitmath{.987\linewidth}{m_0=\min(B-r,2(e-B)+r),\qquad
       \eta=\tfrac14\max(0,\varepsilon-m_0),\qquad
       Y_\pm=Y\pm\eta .}
\end{equation*}
All bounds for \eqref{calc:192f} persist since \(\eta\le\varepsilon/4\)
and \(T>\varepsilon\). The change of \(T_2\) at the centre
has order at least \(M-A+T/2\). In its norm the pure change
has order at least \(M-\varepsilon+T\), and the polar
has order at least \(M-\varepsilon+T/2+B\), both \(>M\).
On \(Y_-\) the second minor is test-ordinary since
\begin{equation*}
\fitmath{.987\linewidth}{2(2Y_-+\Gamma)+B-t
          =T-\varepsilon+2e-B+r-4\eta>0}
\end{equation*}
by \(T>2\varepsilon-B,\ B\le e\). This is the only
ordinary test check in \eqref{calc:192g} which had used the
stronger bound on \(T\). On the open ideal above \(Y_+\)
the two scalar margins for the fourth norm and the
second-minor norm are
\begin{equation*}
\fitmath{.987\linewidth}{B-r-\varepsilon+4\eta,\qquad
                   2(e-B)+r-\varepsilon+4\eta ,}
\end{equation*}
both nonnegative. On \(Y_-\) the test fourth norm has
margin
\(T-\varepsilon+B-r-4\eta>0.\)
Indeed \(B-r+m_0=B\) in both rows of \eqref{calc:192c}.
The centred quotient therefore still cancels pointwise.
In the two final fourth-norm changes the additional gain
\(\min(T/2+W-B,T+\Gamma,2T)\) exceeds \(\varepsilon\)
since \(W-B\ge f>\varepsilon\). This proves \eqref{calc:192i}.

For primitive quadratic tests at odd \(s\ge13e\), first
suppose \(u<0\). Then \(S>3l\), so \(l=b'\) by
\eqref{calc:134b} and \eqref{calc:187a} applies. Equality \(u=0\) is impossible by
oddness in the induced case and by \(S=3l\) and \(f<e\)
in the primitive case. For \(u>0\) use the original
scale. Since \(V\ge0\),
\begin{equation*}
\fitmath{.987\linewidth}{D_0-u=4f+2V
             \ge\tfrac43(D_0-e)\ge3e .}
\end{equation*}
The primitive test has \(t<3e\) by \eqref{calc:129a}, so \eqref{calc:192a}
applies without a dominating scalar. For nearby dominating
scalars we have \(T>\varepsilon\), since \(D_0-t>u\).
After the cubic restriction the scaled test satisfies
\(t=3B\). If \(B\ge\varepsilon\), \eqref{calc:192i} already applies.
If \(B<\varepsilon\), then \(T>3e-3\varepsilon>2\varepsilon\)
in the new scale by \(\varepsilon<e/2\). This also covers
the remaining scalar translates.
\end{proof}

\begin{proposition}[Equal increments in the undisplaced range]\label{calcs:D4.7}
For the equal-increment alternative of \eqref{calc:140a},
write \(a=w/3\). If \(s\) is odd and
\[
 s>10e,\qquad s>6a+1,
\]
then every signed comparison holds on the scalar orbit,
including the higher-test boundary \(b=3j\).
\end{proposition}
\begin{proof}
We give the details at the endpoint where the least-break
quadratic induction has \(b=3j\) and is the higher factor.
At this endpoint the hypothesis \(s>12e\) in Proposition~\ref{calcs:D3.38}
excluded a residual term.

By \eqref{calc:189f} it is enough to check ramified inductions.
The two inequalities persist after tame scaling, and the
quartic can be taken to be a quadratic tower if needed.
Write
\begin{equation*}
\fitmath{.987\linewidth}{I=a/2,\quad A=3I/2,\quad B=j/2,\quad D_0=s/4,\quad
 t=b/2,\quad k=\max(D_0,h),\quad M=\max(k,t),\quad
                         \delta=|k-t| .}
\end{equation*}
We use the scalar moves of \eqref{calc:149a}, so a nonzero scalar coefficient
\(q\) means \(h=k>\max(t,D_0)\). In particular \(q=0\)
for \(t>k\). We have \(D_0>3I,\ D_0>2B\).
The source uses Proposition~\ref{calc:131} with \(K=\lceil w/2\rceil\),
\(f=K/4,\ 4f<D_0\), or \eqref{calc:112a} for \(w=1\).
The kernel \eqref{calc:139d} holds here. Its proof uses \(s>4K\)
and \(s>6a\), and for \(w=1\) the earlier \eqref{calc:107r}.
By Proposition~\ref{calcs:D3.6} we may take \(3B\le t<4B,\ M\le4B\).

If \(B\le I\), apply the equal or smaller test-break
calculation of \eqref{calc:157a}. All its uses of the source bound are
\(s>4K,\ k>3I\). Indeed \(M+B>4B,\ M+I>4B\),
the trace, second-minor and cubic bounds of \eqref{calc:157d} use
\(M>3I\), and the final strictness in \eqref{calc:157h} is also
\(M>3I\). The prescribed norm in \eqref{calc:157b} is retained
throughout that argument.

Now suppose \(B>I\). The test exceeds the last source
break, so \eqref{calc:155c} holds, with
\begin{equation*}
\fitmath{.987\linewidth}{W=B+A/2,\quad L_D=B-A/2,\quad
 X=M/2-B,\quad P=2X,\quad Y=(M-A)/2,\quad d=4B-M-A .}
\end{equation*}
Both source supplements are trivial as in \eqref{calc:157b}, by
\(M+B>4I,\ \min(M+B,D_0+A-f)>3I\).
For \(w=1\) there are no such supplements in \eqref{calc:112a}.
The source unit \(V=\alpha z/(z^2+pz+n)\) satisfies
\begin{equation}\label{calc:193b}
\fitmath{.86\linewidth}{v V=P+M-k,\qquad 4v V>\max(4I+1,2).}
\end{equation}
In fact \(P\ge B\). In the upper order \(4(M-k)\ge1\),
and in the lower order \(4(M-3B)\ge1\). Thus \eqref{calc:139d}
identifies both label values on \(1+V\).

\proofstep{1}{Comparison above the least test depth}\hypertarget{proofstep:4783747}{} 

Suppose \(M>3B\). For \(d\ge0\) use \eqref{calc:181b}--\eqref{calc:181c}.
Here \(A+d<B,\ P>B,\ 3P>M\). The estimates for
the two averages and the two refinements there depend
on these inequalities and \(D_0>4f\) in Proposition~\ref{calc:131}.
If \(k\le3B\) the order is necessarily upper, so \(z=\beta\).
The two places where the smaller depth occurs are the
representative of the source norm, which uses \(k>2B\)
as in \eqref{calc:159c}, and its second evaluation at \(y_c^2\),
where \(v y_c^2\ge P>(k-W)/2\).
The upper polynomial calculation \eqref{calc:181c} uses only
\(\delta>0,\ e\ge B,\ d<B\). Thus the same two quotients
agree by \eqref{calc:193b}.

For \(d<0\) use the last part of \eqref{calc:182d}, with the gains
\(A,I\) here. Explicitly \(A<2B,\ M>2A,\ X<Y<P\),
and \(M+\min(A,B)>4B\). The ordinary test quotient
of \eqref{calc:155a} uses this last strict inequality and
\(v(x_A/c)\ge\delta+\min(A,B)\). The joint residual
quotient is \(Q_\nu(N_{E/D}y)\), by \(P>(M-B)/2\),
\(3X+W>M,\ 4X+B>M\). For \(q=0\) it is one.
With a dominating scalar the averaging precision needed
in \eqref{calc:182d} is
\(D_1=\max(0,(4B-M-I)/2)<B-I=B-A+I/2 ,\)
because \(P>B>I\). Hence the same representative and
average give \(Q_\nu(V)\), which agrees on the two sides
by \eqref{calc:193b}. The argument uses only the true quadratic
refinement on \(v y\ge Y\), also available for \(w=1\)
since its lower grade in \eqref{calc:112a} is \((s-1)/2\).
This finishes \(M>3B\) in either order.

\proofstep{2}{The upper endpoint \(M=t=3B\)}\hypertarget{proofstep:4785290}{} Now suppose \(M=t=3B\). 

Here \(q=0,\ k=D_0<t,\ X=B/2,\ P=B,\ C=t-B=2B\).
Write \(E=DH,\ z_E=\beta+c,\ T_i=e_{i,E/H}\).
At \(v y\ge X\) the four test minors have orders at least
\begin{equation*}
\fitmath{.987\linewidth}{X+A/2,\quad B+I/2,\quad 3X+A/2,\quad 2B .}
\end{equation*}
In particular \(T_2\) is strictly ordinary and \(T_4\)
is ordinary but possibly visible. In dividing the test
norm by \(1+T_1\), the terms \(T_1T_3,T_1^2T_2,T_2^2\)
all have order \(>C\). Thus the only additional factor
in the quotient of integrands in \eqref{calc:180c} or in the
\(d<0\) calculation is
\begin{equation}\label{calc:193c}
\fitmath{.86\linewidth}{\psi_H(-cT_4(y)).}
\end{equation}
It is trivial on \(v y>X\), and constant on every coset
modulo that open ideal by the norm expansion. The first
localization by \(v y>Y\) remains valid since \(Y>X\)
and \(4Y>C\). For the other ordinary bounds use
\(2Y+I/2=M-I>M-B,\ 3Y+W>M,\ 2Y=M-A\)
with the open inequality for the source norm. Here
\(A<3B/2\) and \(I<B\).

Suppose \(d=B-A\ge0\). Keep the cubic as in \eqref{calc:180c}.
The source expansion uses \(3P=M>k-A\), and on the test
\(R=P+A=B+A\) satisfies \(2R>C\). The quotient other
than \eqref{calc:193c} remains constant modulo \(v>X+d/2\) by
\(2P+d=M-A,\ 3X+W=M-d/2,\ L_D>d\).
Average on \(v y'\ge P\) as in \eqref{calc:180d}. This is strictly
inside that precision since \(P-X-d/2=A/2>0\).
The test trace is ordinary and its second minor is
killed by \(2P+I/2>C\), replacing the strict \(2P>C\)
used earlier. The other two inequalities are
\(2P+W>M,\ P+L_D>M/2\). For the latter, \(d\ge0\)
gives \(A<B\) since \(w=4A\) is odd and \(4B=2j\)
is even. Thus the average selects
\begin{equation*}
\fitmath{.987\linewidth}{y_c=L/(\beta+c)\pmod{v>X+d/2},\qquad
     vL=-k/2-B,\qquad v y_c=X+\delta/2>X ,}
\end{equation*}
where \(L\) represents the inverse source norm as in
\eqref{calc:181b}. The norm precision \(B-A+I/2\) still exceeds
\(d\). In particular \eqref{calc:193c} is one on this entire class.
The second evaluation uses \(P>(k-W)/2\) as before.
This gives exactly \eqref{calc:181b}.

For the two test arguments of \eqref{calc:180e}--\eqref{calc:181c}, the
bounds are
\begin{equation*}
\fitmath{.987\linewidth}{h_0=t-A,\quad R+B-C=A,\quad 2R-C=2A,\quad
 3R/2-C=3A/2-B/2,\quad 2R-h_0=3A-B .}
\end{equation*}
Thus the last two bounds are strictly larger than \(-B\).
Here \(r=t-j=B\), so \(r+2\delta+I>C/2\) and
\(2r+\delta>C\). The test differential, the cancellation
of the scalar refinement and the lifting of \eqref{calc:181c} all
remain valid, the last by \(e-d+\delta>0\).

Finally if \(d<0\), then \(A>B\). The test trace is
already ordinary since \(X+A/2>B\), and \(P>Y\) makes
the source refinement at the norm trivial. The cubic
vanishes by \(3X+W>M\). Only \eqref{calc:193c} remains.
We use the closed averaging ideal at \(Y\). On \(v y'\ge Y\) the test
second minor is killed by \(2Y+I/2=M-I>M-B\)
and its trace is ordinary by \(Y+A/2=M/2>B\).
The source trace is ordinary by \(Y+L_D>(k-A)/2\),
and \(2Y=k-A+\delta>k-A\) kills the source norm.
The formal phase is therefore one on this closed
ideal. It lies in \(v>X\), so \eqref{calc:193c} is invariant under
translation by it. Averaging selects \(v y>X\),
which kills \eqref{calc:193c}. The test scalar argument has
\(v(x_i/c)\ge\delta+B>B\), so its height is strictly
below \(j=C\). The two actual and formal test
quotients are one by the ordinary midpoint calculation
of \eqref{calc:155a}, and \(M+\min(A,B)=4B\) is replaced in that
calculation by the strict gain \(\delta\) in the argument.
Indeed the scaled coefficient gains of \eqref{calc:181c} are
\(\delta+A,2\delta+I,3\delta+A,4\delta\), so
\(v\Delta\ell>2B,\ v(\Delta x/c)>B\) by \eqref{calc:149e}.
The source unit is ordinary by \(P+\delta>Y\).
Thus the same differential as in \eqref{calc:154a} gives equality.
Thus the remaining equidistant problem above \(10e\)
is confined to the displaced construction of \eqref{calc:144a}--\eqref{calc:146a}.
\end{proof}

\begin{corollary}[Removing the equidistant rounding condition]\label{calcs:D4.8}
For equal increments \(a=w/3\), every signed comparison
holds when \(s\) is odd, \(s>10e\), and \(s>6a=2w\).
Thus the remaining displaced equidistant range above \(10e\)
is confined to \(10e<s<2w\). In particular, every equidistant
source at \(e=1\), \(s=11\) is covered.
\end{corollary}
\begin{proof}
By Proposition~\ref{calcs:D4.7} only \(s=6a+1\) remains. For a ramified
induced or primitive quadratic core, first restrict along
any totally ramified tame cubic. The proof of Proposition~\ref{calcs:D3.50},
including the transition after \eqref{calc:189c}, shows that the
normalized comparison is equivalent to the one over the
new field. There \(s'=3s>6(3a)+1\), so Proposition~\ref{calcs:D4.7} applies,
including for primitive tests. Proposition~\ref{calc:146h}
covers all other tests. Oddness excludes \(s=2w\).
When \(e=1\), the case \(s=11\) follows from \(w=3a<6\).
\end{proof}

\section{The common norm coefficient and repeated lines}\label{sec:group-D4.9}\runningguide{Part \thepart\quad\S\thesection\qquad The common norm coefficient and repeated lines}

A repeated scalar line can contribute to both norm expansions.
We identify the coefficient common to the two calculations and
then determine the contribution of a dominating scalar.

\subsection{Strict pairs and repeated scalar lines}

\begin{proposition}[Strict pairs below the test break]\label{calcs:D4.9}
For strict pairs with breaks \(i<b'\) and odd \(s\), all
signed tests without a dominating scalar agree if
\[
 s>\max(10e,4(i+b')).
\]
All tests, including every scalar translate, agree if
\[
 s>\max\bigl(10e,4(i+b'),\min(6b',8e+2b')\bigr).
\]
In particular the full assertion holds at every odd \(s>10e\)
when \(b'\le5e/3\) and \(i+b'\le5e/2\).
\end{proposition}
\begin{proof}
For the strict pairs of \eqref{calc:140a} put \(I=i/2,\ C=b'/4\),
\(A=I+C,\ F_*=C+I/2,\ D_0=s/4\).
In the absence of a dominating scalar, a lower scalar
can be moved to the quartic or absorbed into the higher
test as in \eqref{calc:149a}, even below \(12e\).

It suffices to prove the assertions when \(s<16e\).
Here \(D_0>4F_*=i+b'\) implies \(i<2e,\ b'<4e\).
Also \(C>I/2\), and
\begin{equation*}
\fitmath{.987\linewidth}{D_0>2A,\quad D_0>I+3C,\quad
        D_0>K=\max(b',\lceil w/2\rceil),\quad w=2i+b'.}
\end{equation*}
Consequently \(s>6i,\ s-2i>3b'\), so we have the
enhanced construction and the undisplaced line of Proposition~\ref{calc:131}
as in \eqref{calc:182d}, with \(f=K/4,\ C\le f<A,\ 2f\ge A\).
Indeed \(s-2i>3b'\) excludes a primitive relative block
by \eqref{calc:140b} and gives the relative induction by \eqref{calc:134b}.
All these uses of \eqref{calc:137b} are at \(s>6i\) in the strict
family, as in \eqref{calc:143a}. The description is stable under
the lower moves of \eqref{calc:133a}. For a primitive test use
Proposition~\ref{calcs:D3.50}, since the inequalities are homogeneous, the
enhanced relative coefficient remains a presentation over
the cubic, and the same relative inducing break follows
from \(s-2i>3b'\). Thus take \(3B\le t\), with \(B=j/2\).

By Proposition~\ref{calcs:D3.6} it suffices that \(M=\max(k,t)\le4B\), with
\(k=\max(D_0,h)\) and the same scalar conventions as
Proposition~\ref{calcs:D4.7}. This forces \(B>F_*>I\). Hence the test
exceeds the last permutation break, and we have the
unchanged increments and gains \eqref{calc:155c}. We use \(P=M-2B\),
\(V=\alpha z/(z^2+pz+n)\) and \(d=4B-M-A\)
as in Proposition~\ref{calcs:D3.38}. Here \(vV=P+M-k\).
We show the precise kernel assertion
\begin{equation}\label{calc:193f}
\fitmath{.86\linewidth}{\mu(1+V)=1\quad\text{if }q=0\text{ or }P>2C.}
\end{equation}
The second case follows by \eqref{calc:182f}, whose proof uses
\(D_0>K,\ s>2w\). For \(q=0,\ P\le2C\), we have
\(P>A\). Indeed if \(d\ge0\), then \(P\ge B\ge A\),
and equality \(B=A\) at \(M=3B\) is impossible since
\(2j\) is even and \(w\) is odd. If \(d<0\), then
\(P>(M-A)/2>(I+3C)/2\). Thus \(P\le2C\) forces
\(I<C\), giving \(P>A\) again.

For either odd line \(v_1=t'/\beta\) or \(t'\beta\)
of order at least \(P\), use the two Fourier quotients
at the end of \eqref{calc:180a} with source depth \(D_0\) and
midpoint \((D_0-A)/2\). The two perturbations at
the midpoint have margin \(P-A>0\). In Proposition~\ref{calcs:D2.10} the
cubic dies above \(w-K\), and the norm margin is
at least \(D_0+P-2(A+f)>0\), since \(D_0>4f,\ 2f\ge A\).
Consequently \(\mu(1+v_1)=1\). In expanding \(V\)
one may drop \(p\beta\) in the denominator modulo
orders \(>2A\). Indeed \(P+B=M-B\ge2M/3>2A\)
since \(P>A,\ P\le2C\) imply \(I<C\), and \(M>2I+4C\).
In the lower order expand in \(n/\beta^2\), in the
upper in \(\beta^2/n\). Every summand is on an odd
power of \(\beta\) with order \(\ge P\).
The parity argument of \eqref{calc:180a} reduces it to the two odd
lines to precision \(P+A>2A\). Products of increments
have order \(\ge2P>2A\). Since \eqref{calc:182f} kills orders
\(>2A\), this proves \eqref{calc:193f}.

It remains to check the joint comparison. For \(M>3B\)
repeat \eqref{calc:182d} with \eqref{calc:193f}. The two source supplements
are trivial by
\begin{equation*}
\fitmath{.987\linewidth}{M+B\ge4B>2I+4C,\qquad
            \min(M+B,D_0+A-f)>I+4C .}
\end{equation*}
For \(d\ge0\) the averaging precision for \(q=0\)
is \(d<B-A+I/2\). If \(q\ne0\) the additional bound
\((A+d-I)/2<B-A+I/2\) is exactly \(P>2C\).
For \(d<0\) use the second calculation of \eqref{calc:182d}
with the same proviso when \(q\ne0\). Its other bounds
use \(M>2A,\ B>A-I/2,\ M>3B\). If \(k\le3B\)
we are in the upper order with \(q=0\), and the only
smaller-depth bounds needed for \eqref{calc:181b} are \(k>2B\)
and \(P>(k-W)/2\), as in Proposition~\ref{calcs:D4.7}.

For \(M=3B\) use precisely \eqref{calc:193c} and the two averages
there. To check the changes with \(A=I+C\), the positive
gain \(I/2\) of \(T_2\) is unchanged. The open ordinary
bound is \(2Y+I/2=M-F_*>M-B\).
When \(d\ge0\) we have \(A<B\), and the precision
of the norm representative \(B-A+I/2\) exceeds \(d\).
When \(d<0\) we have \(A>B\), with \(A<2B\) and
\(M>2A\). Thus \(Y>X,\ 3X+W>M\), and on the closed
ideal at \(Y\) the source norm is killed by
\(2Y=k-A+\delta\) and the test second minor by
\(2Y+I/2>M-B\). In either case the fourth factor
is one on the selected class. The two test arguments
and the differential use exactly the estimates at the
end of Proposition~\ref{calcs:D4.7}, with \(A,I\) as here. This proves the
comparison without a dominating scalar and whenever \(P>2C\).

The stronger bound on \(s\) implies \(D_0>6C\) or
\(D_0>2e+2C\). In the first case \(P\ge M/3>2C\)
and in the second \(P\ge D_0-2e>2C\). Finally, if
\(b'\le5e/3\) and \(i+b'\le5e/2\), both \(6b'\) and
\(4(i+b')\) are at most \(10e\).
\end{proof}

\begin{proposition}[A common norm coefficient inside the test interval]\label{calcs:D4.10}
In the maximal-first-break setting of \eqref{calc:192a} with \(q=0\),
write \(B=j/2\) in the common tame scale. The signed comparison
also holds when
\begin{equation}\label{calc:194a}
\fitmath{.86\linewidth}{{g=|D_0-t|\le u,\qquad
           \epsilon=u-g<g,\qquad 2\epsilon<B .}}
\end{equation}
The assertion is uniform in the number of residue grades involved.
\end{proposition}
\begin{proof}
After the odd tame reduction, use \(\sigma,\lambda,M,X,Y,W,r,\ell,\Gamma\)
as in \eqref{calc:192a}, so \(g=\sigma+\lambda\).
We have
\begin{equation*}
\fitmath{.987\linewidth}{e>2u>4\epsilon,\quad e-f=u+V,\quad
                         2f-e>u .}
\end{equation*}
The last inequality follows from \(3f+V>2e\).
Let \(\alpha_R,\alpha\) be ordinary coefficients of
\(\omega_{R/F},\kappa=\omega_{H/F}\), respectively,
and keep the raw \(\delta_R\) of \eqref{calc:192b}. Write
\begin{equation*}
\fitmath{.86\linewidth}{K=\alpha_R N_{R/F}\delta_R,\quad v K=-w,\qquad
 U=\begin{cases} n/P(0)& t<D_0,\\ 1/n &t>D_0,\end{cases}
 \qquad n=N_{H/F}c,\qquad v(KU)=-2\epsilon .}
\end{equation*}
Signs inside additive terms of this last order are immaterial.

\proofstep{1}{The adjoint of the fourth norm}\hypertarget{proofstep:4797739}{} 

For \(z_0\in F\) of height \(h\) we will use a representative
\(\rho_{z_0}\in D\) with
\begin{equation}\label{calc:194c}
\fitmath{.86\linewidth}{\begin{aligned}
  \psi_D(\rho_{z_0}y)&=\psi_F(z_0 N_{D/F} y)
                           \quad(v y\ge h/4-\epsilon/2),\\
  v\rho_{z_0}&=-A-h/4,\qquad
              N_{D/F}\rho_{z_0}\equiv K z_0
                           \quad\text{to relative order }>2\epsilon .
 \end{aligned}}
\end{equation}
Indeed apply \eqref{calc:130b} first in \(R/F\) at \(z_0\).
The argument \(N_{D/R}y\) has order
\(\ge h/2-\epsilon>(h-e)/2\). The resulting representative
\(d_R\) has order \(-e-h/2\) and norm \(-\alpha_R z_0\)
to relative order at least \(e\), by \eqref{calc:130c}.
In \(D/R\) apply \eqref{calc:130b} at the coefficient
\(\pi_R^{2e}d_R\) of intrinsic height \(h\) after normalizing
the character. Its domain includes \(4v y\ge h-2\epsilon >h-l/2\). Undoing the normalization gives a representative
of the stated order with relative norm \(-\delta_R d_R\)
to precision at least \(f\) in ground orders. The outer norm
increases that precision to \(\min(2f,e+f)>2\epsilon\).
Only the additive assertion of \eqref{calc:130b} is used, valid at
every height by the digit construction as in \eqref{calc:166e}.

We also have
\begin{equation}\label{calc:194d}
\fitmath{.86\linewidth}{N_Dd_1\equiv h_2
                         \quad\text{to relative order }>2\epsilon .}
\end{equation}
On \(v y\ge-e/2-\epsilon/2\) the relative trace has positive
order since \(2f-e>\epsilon\), so \eqref{calc:131f} at one represents
\(\psi_R(N_{D/R}y)\). The relative norm representative of
\eqref{calc:166e} is valid there since \(\epsilon<f\), and has norm
\(-\delta_R\) to precision at least \(f\).
Duality on the closed ideal gives relative order
\(>\epsilon/2\) for the difference from \(d_1\).
The quartic norm raises this to \(>2\epsilon\) by \eqref{calc:139c}.
The mixed term in \(h_2\) gains \(e-V>2\epsilon\)
over \(N_R\delta_R\) as in \eqref{calc:192b}, proving \eqref{calc:194d}.

\proofstep{2}{The repeated scalar lines}\hypertarget{proofstep:4799790}{} 

Normalize \(Q=N_H(X+c)\) as in \eqref{calc:192a}.
The linear term of weight \(\ge B+g>u\) is removed on its
own line. Its product with the quadratic term has weight
\(>2u\). The latter term is \(n/X^2\) below or \(X^2/n\)
above. At \(\gamma\), after division by \(\gamma^2\),
it therefore gives \(U\) through relative order \(2\epsilon\)
since \(\gamma^4\) agrees with \(-P(0)\) to precision \(e\).

Match this term through weight \(2u\) by a product of
squares of lines \(1+z_0/X\) and \(1+X/z_0\), of gaps
\(g'\in[g,u]\). Indeed after this same division they supply
\(z_0^2/P(0)\) and \(1/z_0^2\) to the required precision.
The parities are complementary since \(s\) is odd, and
the residue field is perfect. Doubled terms have weight
\(>2u\) and products of quadratic terms have weight
\(\ge4g>2u\). Thus successive ground digits suffice. With
the sum taken once for each square we obtain
\begin{equation}\label{calc:194e}
\fitmath{.86\linewidth}{\sum\frac{z_0^2}{P(-z_0)}
                     \equiv U\quad\text{to relative order }>2\epsilon .}
\end{equation}
Indeed the denominators agree with their dominant monomials
to precision \(\min(e,4g)>2\epsilon\). Finish at orders
\(>2u\) as in \eqref{calc:192a}, using only gaps \(>u\) thereafter.
In \eqref{calc:167a} we still have \(\operatorname{wt}J>u\) since
\(2g>u\), so the transfer estimates in \eqref{calc:192a} persist.

Consider a repeated line of height \(h\). We use local letters
\(M'=\max(h,D_0),\ \lambda'=M'-h,\ \epsilon'=u-g'\).
Thus \(h=2A-\epsilon'-2\lambda'\).
Put
\begin{equation*}
\fitmath{.987\linewidth}{X_0=(e-\epsilon')/2,\quad Y_0=(M'-A)/2,\quad
 Y_\pm=Y_0\pm\epsilon'/4,\quad
 x_0=d(z_0)/(\beta+z_0).}
\end{equation*}
Here \(v x_0\ge X_0,\ Y_->X_0,\ 4Y_+=h,\ 4Y_-=h-2\epsilon'\),
and \(8X_0-h=2V+2g'-\epsilon'+2\lambda'>0\).
Consequently \eqref{calc:122d} holds on the centre and on \(v y\ge Y_-\).
Indeed \(X_0\) reaches \(L_s\) by rounding, the scalar
norm is ordinary by the last inequality and \eqref{calc:139c},
and \(3X_0+A+e>M'\).
On \(v y>Y_+\) both supplements vanish.
We use the two translations of \eqref{calc:148a}, multiplicative for
the actual integral and additive for the formal one.
They select \(x_0\) modulo \(v y\ge Y_-\) by \eqref{calc:131f}.
In those coordinates the remaining Gaussian is
\(\Psi^0(y)=\Psi_{z_0}(y)\psi_D((\beta+z_0)x_0 y)\),
trivial on \(v y>Y_0\) by \eqref{calc:131f}. The remaining cube
vanishes by \(3Y_-+A>M'\), while the fourth norm gives
\(\psi_D(-\rho_{z_0}y)\) by \eqref{calc:194c}, using \(\epsilon'\)
in its domain. Complete the square by
\(\zeta=\rho_{z_0}/(\beta+z_0)\), of order \(Y_-\).
As \(2\zeta\) lies above \(Y_0\), the square of the
extra factor is
\begin{equation}\label{calc:194f}
\fitmath{.86\linewidth}{\psi_D((\beta+z_0)\zeta^2)
        =\psi_F\left(\frac{z_0 N_D\rho_{z_0}}{P(-z_0)}\right)
        =\psi_F\left(\frac{K z_0^2}{P(-z_0)}\right).}
\end{equation}
The first equality here uses \eqref{calc:194c} again on \(\zeta\).

At the centre the squared supplements are exactly the
squares of \eqref{calc:122h}. Indeed the norm margin of \eqref{calc:192a} increases
by \(e\) upon doubling and is at least
\(e+1/2-\epsilon'+2\lambda'>0\).
Both cubic terms die upon doubling since
\(M'-A-3X_0<e\).
The polynomial displacement of \eqref{calc:192b} has order at least
\(2e-2\epsilon'>h/2\), so the scalar comparison
uses the ordinary law there. Hence \eqref{calc:194e} and \eqref{calc:194f} give
the sole extra factor \(\psi_F(KU)\) in the list calculation.

\proofstep{3}{The pure fourth term of the joint integral}\hypertarget{proofstep:4803328}{} 

All the joint estimates of \eqref{calc:192a} up to the norm substitution
remain valid. In detail \(8X'-M>0\) there uses
\(3g>u\) above and \(4g>u,\ 4p'+2V>u\) below.
The test second minor is ordinary since \(B>\epsilon\),
and the fourth norm vanishes on the residual lattice by
\(4Y+B+\lambda-M=B-r-\epsilon>0\).
The cubic comparisons and the odd and mixed norm
changes are strict by \(V+g>0\). The required gain for
the fourth norm is now \(D_*=2f-B+\epsilon\).
At \(B=e\) the change from \(x_b\) to \(x_a\) is strict
by \(4f-2e>D_*\) and \(f>D_*\), as in \eqref{calc:192a}.
Thus the only possible additional phase is the pure norm
of the approximation error, with deficit
\(d_*=D_*-2p'=\epsilon+2r-B .\)
When \(d_*<0\) it is trivial. When \(d_*\ge0\),
\(r\ge(B-\epsilon)/2\), and in fact \(r>\epsilon\)
by \(r=B/2\) below maximal break and \(e>4\epsilon\)
at maximal break. Both quadratic towers are totally
ramified. Write \(a'\) for the raw ordinary coefficient
of \(\kappa_D=\kappa\circ N_D\) as in \hyperlink{proofstep:4736138}{Step~8} of Proposition~\ref{calc:191l},
\(v a'=-A-r\).

We justify the norm replacement at this precision.
Put \(V_0=X+p'/2=(M-A-r)/2\). Test \eqref{calc:127b} on
\(v y\ge (M-A)/2-d_*/4>Y .\)
As in \eqref{eq:calculation-81}, with \(r_c\) from \eqref{calc:192c}, we obtain
\begin{equation*}
\fitmath{.987\linewidth}{\psi_E((L-d_1r_c)y)
         =\psi_D((\beta+N_{E/D}r_c)N_{E/D}y).}
\end{equation*}
Indeed for \(B<e\) the replacement of \(cT_2\) gains
\(2\Gamma-(A-B)=e-f>d_*/2\); for \(B=e\) it gains
at least \(\min(r,e-f,f-r)>d_*/2\) by \eqref{calc:127g}.
The two trace norms to \(H\) are killed since
\(A+r-2B>d_*/2\), using \(f-e/2>u/2\).
The trace to \(D\) reaches \eqref{calc:131f} by \(r>d_*\).
For \(B=e\) the omitted \(H\)-representatives have
relative gain \((A+f-2B-p')/2=(f+r-e)/2>d_*/4\)
over \(V_0\), using \(2f-e>\epsilon\).

Let \(z_D=\beta+N_{E/D}r_c\) and \(z_E=\beta+c\).
We use \eqref{calc:130b} for this additive norm, of normalized
intrinsic height \(4(M-A)\) over \(D\).
Its domain \(v y>(M-A-r)/2\) contains the test ideal.
By \eqref{calc:130b}--\eqref{calc:130c} and raw duality the representative
\(\Delta\) satisfies
\begin{equation*}
\fitmath{.987\linewidth}{v(\Delta/z_E)=V_0,\qquad
  v(x_*-x_a-\Delta/z_E)>V_0+d_*/4,\qquad
  N_{E/D}\Delta\equiv -a'z_D
                       \quad\text{to relative order }\ge\ell .}
\end{equation*}
For the pure norm substitution the odd gains \(W-B\)
are sufficient and the second gain satisfies
\(\Gamma+d_*/2>d_*\), since \(\Gamma\ge r\).
Hence the extra phase is \(\psi_H(m)\) with
\begin{equation*}
\fitmath{.987\linewidth}{m=c N_{E/H}(\Delta/z_E),\qquad
                           v m=-B-d_* .}
\end{equation*}
Write \(d_H\) for the norm representative at one of \eqref{calc:130b}.
It has order \(-B\). As \(v(m/d_H)=-d_*>-B/2\), we get
\begin{equation}\label{calc:194g}
\fitmath{.86\linewidth}{\begin{aligned}
 \psi_H(m)&=\psi_F(N_Hm/N_Hd_H)
           =\psi_F\big(U N_Da'/\alpha\big).                   
 \end{aligned}}
\end{equation}
To see the last equality, \(N_Hd_H\equiv-\alpha\)
to relative order \(B\), and
\(N_Hm=nN_D(N_{E/D}\Delta)/N_H(P(-c))\).
The relative precision \(\ell\) on \(N_{E/D}\Delta\)
improves under \(N_D\) to at least \(2r>2d_*\)
by \eqref{calc:139c}. The same applies to the relative approximation
of \(N_{E/D}r_c\) by \(c\) in \(E\) when taking its norm
to \(F\): explicitly,
\(N_D N_{E/D}r_c=N_H N_{E/H}r_c\) agrees with \(n^2\)
to order \(>2d_*\) by \eqref{calc:127d} or \eqref{calc:127f}, whose fourth
norm precisions \(2e-B\) and \(f\), respectively,
exceed \(2\epsilon\). Thus \(N_D z_D\) agrees with
\(P(0)\) below or \(n^2\) above, since the smaller
summand is separated by \(g\), giving norm precision
\(\min(A+g,e+2g,4g)>2\epsilon\).
Likewise \(N_H(P(-c))\) agrees with \(P(0)^2\) below
or \(n^4\) above. This gives \eqref{calc:194g} since its argument
has order \(-2d_*\).

\proofstep{4}{Quadratic character and the fourth norm}\hypertarget{proofstep:4807258}{} 

Put \(a'=0\) if \(d_*<0\), so \eqref{calc:194g} now denotes the
extra phase in every case. We claim
\begin{equation}\label{calc:194h}
\fitmath{.86\linewidth}{N_Da'/\alpha\equiv K+\alpha h_2
                         \pmod{v>-w+2\epsilon}.}
\end{equation}
Test \(\kappa_D\) on \(1+y\) with
\(v y\ge (B-\epsilon)/2\).
For \(d_*\ge0\) this lies in its ordinary group since
\((B-\epsilon)/2>r/2\); for \(d_*<0\) the character
is trivial there since \((B-\epsilon)/2>r\).
The odd terms in the norm have order \(>2B\)
by \(A>3B/2+\epsilon/2\). The second and fourth
terms are ordinary since \(B+e-\epsilon>B\)
and \(2B-2\epsilon>B\). Thus
\begin{equation*}
\fitmath{.987\linewidth}{\psi_D(a'y)=\psi_F(\alpha E_2(y)+\alpha N_Dy)
                =\psi_D((d(\alpha)+\rho_\alpha)y).}
\end{equation*}
Here \eqref{calc:131f} applies by \((B-\epsilon)/2>B-A/2\).
By duality the error has order
\(>-A-B/2+\epsilon/2\). The summands have order
at least \(-A-B/2\), so their norms add modulo
orders \(>-w-2B+2\epsilon\), using \eqref{calc:139c} for the
mixed terms and the norm change. By \eqref{calc:194c} the second
norm is \(K\alpha\) at this precision, and by the
\eqref{calc:122h} substitution of \eqref{calc:192a} and \eqref{calc:194d} the first is
\(h_2\alpha^2\). This proves \eqref{calc:194h}.

Finally the displacement is ordinary since \eqref{calc:192b}
gives order at least \(2e-2\epsilon>t/2\).
For the constant projection the degree-two term gives
\(-h_2 U\) through order \(2B\), by reduction in
\(1,c^{-1}\). Indeed the normalized old polynomial agrees
with one to accuracy \(\min(e,4g)>2\epsilon\).
The nearer odd term has order \(\ge2e-\epsilon\)
and gains \(B\) or vanishes on constant projection,
and the farther one is deeper than \(2e\).
Thus the quadratic character in the displacement has
value \(\psi_F(\alpha h_2 U)\). Multiplying it by
\eqref{calc:194g} yields exactly \(\psi_F(KU)\) by \eqref{calc:194h},
as required by \eqref{calc:194e}--\eqref{calc:194f}. The remaining factors
cancel by \eqref{calc:170e} and the transfer in \eqref{calc:192a}. Odd tame
descent gives the asserted signed ground comparison.

\proofstep{5}{Primitive cores and the residual central interval}\hypertarget{proofstep:4809429}{} 

For \(q=0\) the part of the interval in \eqref{calc:192a} which
can still need a comparison is therefore contained in
\begin{equation}\label{calc:194i}
\fitmath{.86\linewidth}{{0<g<u,\qquad
        g\le u/2\quad\text{or}\quad B\le2(u-g) .}}
\end{equation}
All orders here can be divided back by the tame index.
The strict positivity of \(g\) follows from the odd
quartic and quadratic Swans. At the upper endpoint one
can use either Proposition~\ref{calcs:D4.6} or \eqref{calc:194a}.

In particular for a primitive quadratic core without a
dominating scalar it suffices at first break \(2e\)
that \(s\ge 88e/7\). To see this, use the original units
and \(u>0\) as in Proposition~\ref{calcs:D4.6}. We have \(u\le e-f,\ u<2f-e\),
whence \(u<e/3\). Also
\begin{equation*}
\fitmath{.987\linewidth}{2(D_0-3e)-u=7f+3V-5e
              \ge \tfrac73(D_0-e)-5e\ge0 .}
\end{equation*}
Thus \(g=D_0-t>u/2\), by \(t<3e\). If \(g\le u\),
then \(t\ge D_0-u>8e/3\), hence \(B=t/3>8e/9\)
in the scale of the induced comparison divided by the
tame index. Therefore \(B>2(u-g)\), as required.
For a nearby dominating scalar the separate condition
\eqref{calc:192i} still applies. Proposition~\ref{calcs:D4.6} gives the result
on the whole scalar orbit at odd \(s\ge13e\).
\end{proof}

\begin{proposition}[Repeated scalar lines in the central test interval]\label{calcs:D4.11}
In the setting of \eqref{calc:192a}--\eqref{calc:194a}, let
\(q=0\), \(g=|D_0-t|\), and \(\epsilon=u-g\).
The signed comparison holds in both depth orders whenever
\[
 0<g\le u,\qquad B>2\epsilon.
\]
There is no additional lower bound on \(g/u\). Consequently,
at first break \(2e\) and odd \(s>12e\), every primitive
quadratic core without a dominating scalar agrees with sign.
\end{proposition}
\begin{proof}
Retain \eqref{calc:192a}--\eqref{calc:194a}. Write \(P_0=P(0)=P_N(0)\). In the central
interval let \(0<g\le u,\ \epsilon=u-g\). We use throughout
\(3u<e,\qquad 2u<f,\qquad e-V=f+u .\)
Indeed \(u\le e-f,\ u<2f-e\). In particular the proofs of
\eqref{calc:194c} and \eqref{calc:194d} work for every such \(\epsilon\).
The precision in the second norm in \eqref{calc:194c} follows from
\(f>2\epsilon\), and in \eqref{calc:194d} the mixed gain is \(e-V\).

Suppose first that \(q=0,\ B>\epsilon\). There is a list
with the linear term extracted as in \eqref{calc:194a}, squares of lines
of gaps \(g'\in[g,u]\), ground units, and an exact completion
by lines of gaps \(>u\). The full replacement for \eqref{calc:194e} is
\begin{equation}\label{calc:195a}
\fitmath{.86\linewidth}{{\sum_{\rm squares}\frac{z_0^2}{P(-z_0)}
       \ \equiv\ \frac{U}{1+P_0U^2}
       =\frac{n}{P_0+n^2}=:\mathcal V(n)
        \quad\text{to relative order }>2\epsilon .}}
\end{equation}
Count each square once with its multiplicity. This formula has
no lower bound on \(g/u\).

Here are details of the truncation. The linear term has weight
at least \(B+g>u\). Its product with the quadratic term may
now occur at weight \(\le2u\). After extracting the linear
unit, remove each further odd grade through \(2u\) on its
own line. Each such grade has weight \(>u\). In fact modulo
weights \(>2u\) write the normalized polynomial \(1+L+R\),
where \(R=n/X^2\) or \(X^2/n\). Its exact odd factor in the
truncation is \(1+L/(1+R)\). Reduction by \(X^4=P_0\)
is legitimate at \(\gamma\), by \eqref{calc:192b}, the bounds on \(P\)
and \(e>2u\). Thus both odd powers in that factor are on
the two allowed lines, with product above the cutoff.
The even factor is \(1+UY\) with \(Y=X^2\).

Work in the ring of nonnegative weighted order in
\(F[Y,Y^{-1}]/(Y^2-P_0)\), truncated at order \(>2u\),
with \(vY=-2D_0\). The two coefficient weights are distinct
modulo one, and evaluation at \(\gamma^2\) respects this
truncation. The ring has characteristic two. Match the even
factor successively by ground units and squares of lines.
The latter are \(1+aY\) with \(a=z_0^2/P_0\) or \(1/z_0^2\).
At each nonground grade the parity of \(v a\) selects the
orientation, by oddness of \(s\), and perfection gives the
digit. Always divide by the unit just matched. This
retains all products of previous digits. Complete above
\(2u\) by \eqref{calc:107p}--\eqref{calc:107q} as in \eqref{calc:192d}.

The derivation \(Y\,d/dY\) preserves weights. To see that it
descends to the truncation, write the relation in weight zero
as \(Y^2/P_0-1\). Its derivative \(2Y^2/P_0\) has weight
\(e>2u\). On taking the logarithmic derivative of
the product and the coefficient of \(Y\) we obtain
\begin{equation*}
\fitmath{.987\linewidth}{\sum_a\frac{a}{1+P_0a^2}=
                       \frac U{1+P_0U^2}}
\end{equation*}
at weighted precision \(>2u\). The left fractions are
\(z_0^2/(P_0+z_0^4)\) there, and restoring \(P(-z_0)\)
costs relative order at least \(e\). Subtracting the
initial weight \(2g\) gives \eqref{calc:195a}.

The transfer in \eqref{calc:167b} also survives. Put \(d_0=2f+2V\).
In ground orders \(\operatorname{wt}J\ge\min(2g,B+g)>0\),
and \(\operatorname{wt}(XJ')>u\). Indeed through order
\(u\) the normalized list and target contain only even
powers, and \(X(P_N/X^4)'\) has weight at least \(A\).
Differentiate \eqref{calc:167a} and use multiplicativity of the
weighted Gauss valuation, with \(P_N/X^4\) of weight zero.
The value error has order \(>d_0\ge D_0-A,\ 2f\), enough
for both actual and formal characters by \eqref{calc:192a}. For the
logarithmic derivative the two bounds are \(>A\) and
\(>d_0+u\), respectively, since \((P_N/X^4)(\beta)\)
has order at least \(d_0\). These exceed \(e\), and after
adding \(d_0-D_0\) the lower endpoints are \(V,2V\).
This proves the two additive transfers for \(\mathcal H\)
and \(N_D(d_1)X^2\), as well as the projection precision
of \eqref{calc:125c}.

\proofstep{1}{The central interval for \(B>2\epsilon\)}\hypertarget{proofstep:4815207}{} 

As in \eqref{calc:194a}, \(t\) denotes the depth of the minimal
core after the scalar moves.

For a repeated line use the local notation of \eqref{calc:194f}. The
possible failure of \(8X_0>h\) is handled before linearizing.
At the centre and on \(v y\ge Y_-\) the last factor of
\eqref{calc:122d} is to be read as \(\chi_{z_0}(1+N_D y)^{-1}\), where
the argument \(y\) here denotes the current variable.
In fact the lower norm terms are ordinary by \(X_0+A>h/2\),
\(2X_0+e>h/2\). Dividing them by \(1+N_D y\) costs only
terms killed by
\begin{equation*}
\fitmath{.987\linewidth}{5X_0+A-h=3e/2-f-3\epsilon'/2+2\lambda'>0,\qquad
 6X_0+e-h=2(V+g'+\lambda')>0 .}
\end{equation*}
For the first inequality use \(u\le e-f,\ u<e/3\).
All cubic and trace estimates persist. On the residual ideal
\(4Y_-=h-2\epsilon'>h/2\), so the translation and squaring
in \eqref{calc:194f} apply. In particular the square of its extra
Gaussian factor is \(\psi_F(K z_0^2/P(-z_0))\).

At \(x_0=d(z_0)/(\beta+z_0)\) put \(N_0=N_D x_0\).
Both \(X_{z_0}\) and \(N_0\) have order at least
\(4X_0=2e-2\epsilon'\), and
\(v(X_{z_0}-N_0)\ge 4X_0+\epsilon'.\)
Indeed the odd terms in \eqref{calc:192b} have order at least
\(2e-\epsilon'\). For the even term use \eqref{calc:194d} and
the norm approximation to \(N_D d(z_0)\) in \eqref{calc:192a},
of relative precision at least \(2f\). Thus the ratio
\((1+X_{z_0})/(1+N_0)\) is ordinary since
\(2e-\epsilon'>h/2\). After squaring, dropping its
denominator in the exponent is legitimate by
\(e+8X_0-h>0\). The same precision \(2f\) suffices to
substitute \(N_D(d_1)z_0^2/P(-z_0)\) there, since
\(h-4X_0-e=2f-e+\epsilon'-2\lambda'<2f\).
The cubic phases die upon doubling as in \eqref{calc:194a}.
We therefore get precisely the squared list identity,
with the additional factor in \eqref{calc:194f}. The other lines
are covered by \eqref{calc:192a}. By \eqref{calc:195a} the complete extra
factor is \(\psi_F(K\mathcal V(n))\).

In the joint calculation with \(q=0\) the fourth
test term needs \(8X'+B>t\), since the ordinary
threshold on \(H\) is \((t-B)/2\). This holds by
\(8X'-M\ge-\epsilon\), using \(p'=f-r>u/2\).
For the displacement we have \(vX_c\ge2e-2\epsilon\) and
\(4e-4\epsilon-t=2V+2g-\epsilon+2\lambda\).
There is no scalar eighth coefficient. The second minor
is ordinary by \(B>\epsilon\), and the residual fourth
norm has positive margin \(B-r-\epsilon\).
The bounds in \eqref{calc:192c} for the other terms are unchanged,
using \(V+g>0\) in the strict cubic and mixed comparisons.
In particular at \(B=e\) the change from \(x_b\) to
\(x_a\) costs nothing by \(3f+V>2e\) and \(g>0\).

The proof of \eqref{calc:194g} now applies with
\(d_*=\epsilon+2r-B\). If \(d_*\ge0\), then \(r>\epsilon\)
also in the row \(B=e\), because \(r\ge(e-\epsilon)/2\)
and \(e>3\epsilon\). The other strict bounds there follow
from \(2f-e>u,\ e-f\ge u,\ f>2u\). In particular
\(f-r>d_*/2\) and \(2(f+r-e)>d_*\) at \(B=e\).
Retain both terms of each norm denominator. Specifically
\begin{equation*}
\fitmath{.987\linewidth}{\begin{aligned}
  N_D(\beta+N_{E/D}r_c)&\equiv P_0+n^2,\\
  N_H(P(-c))&\equiv (P_0+n^2)^2
 \end{aligned}
                 \qquad\text{to relative order }>2\epsilon .}
\end{equation*}
For the first congruence expand about the larger summand
and use the mixed gains \(A,e,A\) of \eqref{calc:139c}, and
\(N_D N_{E/D}r_c=N_H N_{E/H}r_c\) as in \eqref{calc:194g}.
For the second, \(c^2/(-n)\) agrees with one to
precision \(B>2\epsilon\), and the old polynomial's
other coefficients gain at least \(e\). The two leading
terms have different orders. Thus \eqref{calc:194g} becomes
\(\psi_F(\mathcal V(n)N_Da'/\alpha)\), still taking
\(a'=0\) when \(d_*<0\). The proof of \eqref{calc:194h} uses
only \(B>2\epsilon,\ 2f-e>\epsilon,\ e>2\epsilon\)
and the already checked norm precisions.

For the constant projection in \(1,c^{-1}\), replace
\(P(-c)\) by \(P_0+n^2\) and \(c^2\) by \(-n\) to
relative order \(>2\epsilon\). The inverse denominator
has the same precision in this valuation basis. Either
odd power has constant component gaining at least \(B\)
by the quadratic equation, including when both odd terms
are of order \(\le2e\). Their orders before projection
are \(\ge2e-\epsilon\). The normalization by the old
constant component costs nothing, since the old
polynomial divided by its dominant monomial is ground
to this precision and has the same two leading terms.
Consequently the change of constant component divided
by its old value is \(-h_2\mathcal V(n)\) modulo orders
\(>2B\). Products from the inverse components are
equally negligible by their gain \(B\). Its character
is \(\psi_F(\alpha h_2\mathcal V(n))\).
Combining with the preceding norm by \eqref{calc:194h} gives
\(\psi_F(K\mathcal V(n))\), which agrees with the list.
The remaining factors cancel by \eqref{calc:170e} and the transfer
after \eqref{calc:195a}. Signed descent gives the comparison
in both depth orders.

In particular every primitive quadratic core without
a dominating scalar agrees for first break \(2e\)
at odd \(s>12e\). Indeed in the interval, after the tame
reduction \(3B=t\ge D_0-u>8e/3\), so \(B>2u\).
Outside the interval use \eqref{calc:192a}, and when \(u<0\)
use \eqref{calc:187a} as in Proposition~\ref{calcs:D4.6}.
\end{proof}

\subsection{The central interval and dominating scalars}

\begin{proposition}[The central interval for smaller test breaks]\label{calcs:D4.12}
Keep the maximal-first-break setting of \eqref{calc:192a}.
After the scalar moves, put \(d=c+q\), \(k_d=-v(d)\),
\(g=|k_d-D_0|\), and \(\epsilon=u-g\), with either \(q=0\)
or a scalar dominating both depths. The signed comparison holds
when
\[
 0<g\le u,\qquad B\le2\epsilon.
\]
Together with Proposition~\ref{calcs:D4.11}, this proves all quadratic
tests without a dominating scalar at first break \(2e\)
and odd \(s>12e\).
\end{proposition}
\begin{proof}
We use \(d=c+q\), where \(q=0\) or \(h=-v q>\max(D_0,t)\).
Set \(k_d=-v d,\ M=\max(k_d,D_0),\ \sigma=M-D_0,\ \lambda=M-k_d,\ g=\sigma+\lambda,\ 0<g\le u,\ \epsilon=u-g\).
Put \(p_d=\Tr_H d,\ n_d=N_H d,\ Q=N_H(X+d)\).
For now there is no restriction on \(B\).

Choose a list \(F_0\) as in \eqref{calc:167a} with every nonzero shift
of gap at least \(g\). Indeed through weight \(2u\) the
linear term has weight \(\ge g\), the quadratic has weight
\(2g\), and no nonground even grade occurs below \(2g\).
We use ordinary lines on odd grades and the squares in \eqref{calc:195a}
on the nonground even grades. Products of positive increments
have weight at least \(2g\). Above the cutoff use \eqref{calc:192a}.
Then \(\operatorname{wt}J\ge g>0\). The transfer of values
in \eqref{calc:195a} still holds. For additive transfer combine
the displacement with the centre norm before using \eqref{calc:167c}.
By \eqref{calc:194d} with precision \(>2u\) the polynomial
\(\mathcal H-CX^2,\ C=N_Dd_1\), has excess at least
\(A+V\), since \(A+V-(2f+2V)=u\). The logarithmic
derivative error has order \(\ge2f+2V+g>e\).
Adding \(A+V-D_0\) gives \(2V+g>0\), as required.

\proofstep{1}{The unsquared scalar factor}\hypertarget{proofstep:4822491}{} 

Write \(z_i\) for a line, \(h_i=-v z_i\), \(g_i=|h_i-D_0|\),
\(M_i=\max(h_i,D_0)\). For \(0<g_i\le u\) use \eqref{calc:130b}
in \(R/F\) to choose \(r_i\in R\) with square and norm
agreeing with \(z_i\) to relative order \(\ge e\). Thus
\(N_Dr_i\) agrees with \(z_i^2\) to relative order \(\ge2e\).
Write \(E_2=e_{2,D/F}\). The tower formula for \(E_2\) gives
\(v(E_2(r_i y)-z_i E_2(y))\ge2v y-h_i+2e .\)
The term through \(\Tr_R N_{D/R}\) gains
\(e+e\) and that through \(N_R\Tr_{D/R}\)
gains \(e+2f\). We can therefore take \(d(z_i)=d_1r_i\)
in \eqref{calc:131f}. The same substitution of second minors works
on \(Y_-\) in \eqref{calc:194f} by \(2e-A-(u-g_i)/2>0\).

Let \(Q_\theta^0\) be the quadratic part of \eqref{calc:122c} and put
\begin{equation*}
\fitmath{.987\linewidth}{Q_0(x)=\psi_F(-E_2(x))\psi_D(d_1x),\qquad
 \delta_i=\rho_{z_i}/(\beta+z_i).}
\end{equation*}
We use \eqref{calc:194c} with the full allowance \(u\) for each representative.
On the residual ideal the centred Gaussian of \eqref{calc:194f} is
\(Q_\theta^0(y)Q_0(r_i y)\). The extra factor beyond
\eqref{calc:168b}, with its \(\delta(z_i)\) still denoting \eqref{calc:122h}, is
\begin{equation}\label{calc:196a}
\fitmath{.86\linewidth}{[Q_\theta^0(-\delta_i)Q_0(-r_i\delta_i)]^{-1}.}
\end{equation}
The argument preceding the joint calculation in the proof of
Proposition~\ref{calcs:D4.11} works without doubling. The denominator error for the ordinary ratio
has margin \(4X_0+2e-\epsilon'-h_i=2(V+g_i+\lambda')>0\),
and \(h_i-4X_0=2f+\epsilon'-2\lambda'<2e\). The square
approximation in the cube gains \(e>M_i-A-3X_0\).
Translation by \(-\delta_i\) then gives \eqref{calc:196a}.
For \(g_i>u\) \eqref{calc:192a} gives no extra factor. We can include
these indices in \eqref{calc:196a} with the same definitions, since
\(v\delta_i>(D_0-A)/2,\ v(r_i\delta_i)>-A/2\).
A zero shift has both increments zero.

We specify the offsets used simultaneously in \eqref{calc:196a}
and \eqref{calc:196e}. Write \(I=e\) here, or use the first
gain \(I\) in the applications with \(D_0=I+3f+V\).
Take \(u_D\) from the actual source after removing the
cubic on \(4v_Dx>s-w\), as in the proof of
Proposition~\ref{calcs:D3.50}, and restrict it to grade
\(2f+2V+1/2\). For a line of height \(h_i\)
and gap \(g_i\le u\), put \(M_i=\max(D_0,h_i)\),
\(\lambda_i=M_i-h_i\), \(\epsilon_i=u-g_i\) and
\(X_i=(I-\epsilon_i)/2\). Then
\[
 4X_i=2f+2V+2g_i\ge 2f+2V+1/2,\qquad
 X_i+A-h_i/2=I/2+\lambda_i>0 .
\]
The same source bound holds at \(X_c=(I-\epsilon)/2\)
in \eqref{calc:196e}, since \(g\ge1/4\). The trace to \(D\)
preserves this lower bound. For a dominating scalar the
ground trace there has order at least \(X_c+W\), with
\(X_c+W-M/2=I/2+W-A>0\). Thus the scalar offsets on
these traces enter only through the ordinary law. Choose
each from the actual character on its closed midpoint,
using \(\chi\) at \(q\) also in the reference. The
trace-square identity then gives the same pure refinements
on the two sides. In particular this choice makes no
ordinary approximation to the scalar value at a fourth norm.

\proofstep{2}{The product of the polar terms}\hypertarget{proofstep:4824412}{} 

Let the list include its multiplicities. In calculations through
weight \(2u\) take multiplicities modulo four, including negative
ones. Put \(P_i=P(-z_i)\). Then
\begin{equation}\label{calc:196b}
\fitmath{.86\linewidth}{{\psi_D\left(\sum_{i<j}(\beta+r_i r_j)\delta_i\delta_j\right)
     =\psi_F\left(K\,\frac{(P_0+n_d^2)n_d}{N_H P(-d)}\right).
       }}
\end{equation}
Here the two polar forms are \(\psi_D(\beta xy)\) and
\(\psi_D(xy)\), respectively. In the second, the product
of the two traces is killed. Indeed
\begin{equation*}
\fitmath{.987\linewidth}{v\delta_i\ge a_1=(D_0-A)/2-\epsilon/4,\qquad
 v(r_i\delta_i)\ge a_2=-A/2-\epsilon/4 .}
\end{equation*}
Both polar characters on the indicated ideals have exponent
two and each quadratic value has fourth power one by doubling
past its midpoint. Thus these multiplicities also suffice
for the product of \eqref{calc:196a}.

For \(v x\ge-A-u/2\), \eqref{calc:194c} at one gives
\(\psi_D(x)=\psi_F(N_Dx/K)\) by using \(x/\rho_1\).
We apply this separately to each of the two polar terms.
The norm precisions in \eqref{calc:194c} and for \(r_i\) give the
ground exponent
\begin{equation*}
\fitmath{.987\linewidth}{K\sum_{i<j}
               \frac{(P_0+z_i^2z_j^2)z_i z_j}{P_iP_j}.}
\end{equation*}
Indeed every argument before taking norms has order
\(\ge-A-\epsilon/2\), and signs are immaterial at this
precision. It remains to calculate the sum modulo orders
\(>w=2D_0+2u\).

We use the weighted truncation through \(2u\) in \(X^4=P_0\)
at weight \(-D_0\). For a rational function \(G\) denote
by \(D_jG\) the coefficient of \(Z^j\) in \(G(X+Z)\).
The operators \(X^jD_j,\ j=1,2\), preserve weighted order
and descend to this truncation, since \((X+Z)^4=X^4+Z^4\)
in characteristic two. In particular one may calculate
\(D_jF_0/F_0\) from \(Q\), with error of weight \(>jD_0+2u\).
To see this for nonzero dominant weights, expand
\(F_0(X(1+Z))/F_0(X)\) and use \eqref{calc:167a} with \(P_N/X^4\)
and its first two scaled derivatives zero in the truncation.
The dominant monomial of \(Q\) is kept on both sides.

Put \(S_j=\sum_i z_i^j/(P_0+z_i^4)\) for \(0\le j\le3\).
Then \(D_1F_0/F_0=S_0X^3+S_1X^2+S_2X+S_3\) at the indicated
precision. The constant coefficient of \(D_2F_0/F_0\)
in the basis \(1,X,X^2,X^3\) is the pair sum with numerator
\(z_i^3z_j^3+P_0(z_i^2+z_i z_j+z_j^2)\)
and denominators \((P_0+z_i^4)(P_0+z_j^4)\).
Adding \(P_0(S_2S_0+S_1^2)\) removes exactly
\(P_0(z_i^2+z_j^2)\) in each pair. This proves the desired
sum is determined by the first two derivatives. Evaluate
it on the two factors \(X+d,X+\bar d\) of \(Q\).
The result is the fraction in \eqref{calc:196b}, since all replacements
of \(P_0+z^4\) by \(P(-z)\) cost relative order \(\ge e>2u\).
The argument over \(H\) is simply polynomial multiplication
followed by taking the invariant coefficients. It requires
no scalar identity at a nonground shift.

\proofstep{3}{The joint fourth norm for small \(B\)}\hypertarget{proofstep:4827360}{} 

We treat \(q=0\) and a dominating scalar together. Put
\begin{equation*}
\fitmath{.987\linewidth}{\begin{gathered}
 m=M-A,\quad b_0=\max(B,\epsilon),\quad
 \ell=B/4,\quad W=A+\ell,\quad\Gamma=e-B/2,\\
 Y_-=m/2-b_0/4,\qquad Y_+=m/2+(b_0-B)/4,\qquad
 X_c=(e-\epsilon)/2 .
 \end{gathered}}
\end{equation*}
Here \(B<e,\ 2Y_-+2Y_+=2(M-W)\), and
\(4Y_-=k_d-\epsilon-b_0\). The trace gains of \(E/D,E/H\)
are \(\ell,W-B\). The second minor over \(H\) gains
\(\Gamma>2u\), and \(W-B>2u\). These inequalities
also hold for norm expansions with two vectors of different
orders, after factoring one of the vectors.

We first construct a representative \(\Xi\) on \(v y\ge Y_-\)
satisfying
\begin{equation}\label{calc:196d}
\fitmath{.86\linewidth}{\psi_H(d N_{E/H}y)=\psi_E(\Xi y),\qquad
 v\Xi=-A-k_d/4,\qquad
 N_{E/F}\Xi\equiv K^2 n_d
                      \quad\text{to relative order }>2\epsilon .}
\end{equation}
Choose \(\zeta\) of trace one over \(D\), \(v\zeta=-\ell\),
by the trace ideal. Put \(b_\zeta=N_{E/D}\zeta,\ V_\zeta=N_{E/H}\zeta\),
\(s_\zeta=\Tr_H V_\zeta,\ p'= \Tr_H(dV_\zeta)\).
Then \(v V_\zeta=-B\) and
\(v(s_\zeta-1)\ge e-B>\epsilon .\)
Indeed \(\bar V_\zeta=N_{E/H}(1-\zeta)\). The first,
second and third minors have orders at least \(A-B,e-B, A-3B/2\) respectively, and \(2V_\zeta\) has order \(e-B\).
We use \(f>B/2\) for the third.

Write \(y=a+b\zeta\), with \(v a\ge Y_-,\ v b\ge Y_-+\ell\)
by taking the trace over \(D\). The mixed terms in its
fourth norm are killed since \(\Gamma,W-B>\epsilon+b_0-B\).
Thus the phase is
\(\psi_F(p_d N_Da+p' N_Db)\). We may take
\(\Xi=(1-\zeta)\rho_{p_d}+\rho_{p'} ,\)
with zero representative at zero. Indeed \(v p_d\ge-k_d+B\)
and \(v p'\ge-k_d\), so both domains in \eqref{calc:194c} hold by
\(\epsilon+b_0-B\le2\epsilon\). In the trace pairing the
extra terms \(2b b_\zeta\rho_{p_d},2a\rho_{p'}\) vanish
by \(e>\epsilon+b_0\). Taking the relative norm gives
\(b_\zeta\rho_{p_d}^2+\rho_{p_d}\rho_{p'}+\rho_{p'}^2\).
Each term has order at least \(-2A-k_d/2\), so \eqref{calc:139c}
allows adding the three quartic norms with precision
\(>2\epsilon\) relative to that bound multiplied by four.
After division by \(K^2\) the answer is
\begin{equation*}
\fitmath{.987\linewidth}{p_d^2N_H V_\zeta+p_dp'+(p')^2
               \equiv n_d s_\zeta^2\equiv n_d .}
\end{equation*}
For clarity, the exact quadratic identity in characteristic
zero is
\begin{equation*}
\fitmath{.987\linewidth}{p_d^2N_H V_\zeta-s_\zeta p_d p'+(p')^2
            =n_d(4N_H V_\zeta-s_\zeta^2).}
\end{equation*}
Here \(v(4N_H V_\zeta)=2e-2B>2\epsilon\).
Changing signs costs at least \(e\) in relative order, and
restoring the factor \(s_\zeta\) in the middle term costs
at least \(e-B+B=e\).
This proves \eqref{calc:196d}, including the valuation by taking norms.

\proofstep{4}{Centre and localization}\hypertarget{proofstep:4830479}{} 

We use \(r_d\in RH\) of \eqref{calc:127d} at \(d\), and put
\begin{equation*}
\fitmath{.987\linewidth}{z_E=\beta+d,\quad z_D=\beta+N_{E/D}r_d,\quad
 x_a=d_1r_d/z_E,\quad \delta=\Xi/z_E .}
\end{equation*}
Thus \(v x_a=X_c,\ Y_--X_c=(f-\lambda)/2-b_0/4>0\)
and \(v\delta=m/2-\epsilon/4\ge Y_-\).
Here \(f>2u,\ \lambda\le u,\ b_0\le2\epsilon\).
Let \(\Psi_E\) be the formal Gaussian with the original offsets.
On \(v y\ge Y_-\), writing \(T=\Tr_{E/D}\), we have
\begin{equation}\label{calc:196e}
\fitmath{.86\linewidth}{\Psi_E^0(y):=\Psi_E(y)\psi_E(d_1r_d y)
   =Q_\theta^0(Ty)\,Q_0(T(r_d y))\,\psi_D(-z_D N_{E/D}y).}
\end{equation}
To see this, the test trace is ordinary there and exceeds
\(M/2\) when a scalar is present. Thus its second minor
contributes \(\psi_H(-d T_2(y))\), including the scalar
since \(qN_HT_1(y)\) is then killed. Replace it by
\(T_2(r_dy)\) with coefficient one, using \eqref{calc:127d} with margin
\(2Y_--k_d+2\Gamma+B=e-f+\lambda-b_0/2>0\).
In \eqref{calc:148h} the last norm vanishes by
\(A/2+\ell-B-b_0/4>0\). The source half-square splits
as \(Q_\theta^0(Ty)\psi_D(-\beta N_{E/D}y)\).
This gives \eqref{calc:196e}. All three factors are one on \(v y>Y_+\)
by the trace gain \(\ell\), \(2Y_+\ge m\), and \eqref{calc:131f}.

At \(x_a\) and on \(v y\ge Y_-\), the actual integrand
divided by the formal one equals
\begin{equation}\label{calc:196f}
\fitmath{.86\linewidth}{\psi_E(-z_E y^3/3)\,(\xi\chi_H)(1+T_4(y))^{-1},
           \qquad T_4=N_{E/H},\quad\chi_H=\chi\circ N_H.}
\end{equation}
We use \(\chi=1\) in the absence of the scalar. We verify
the precision before applying the full character in \eqref{calc:196f}.
The first minor has order at least \(X_c+W-B\), exceeding
\((k_d-B)/2\) by \(e/2+\lambda-B/4\), and exceeding \(M/2\)
for a dominating scalar by \(e/2-3B/4>0\).
At the centre \(T_2\) has order \(\ge2X_c+e=2e-\epsilon\)
by the product estimate for \(d_1/z_E\) and \eqref{calc:127d},
since \(2\Gamma\ge e\). On the ideal the same holds by
\(2Y_-+\Gamma-2X_c-e=f-\lambda-(b_0+B)/2>0\).
This exceeds \(M/2\), so \(qN_H T_2\) is killed.
The source trace reaches \(L_s\) by \(X_c>(f+V)/2\),
and \(4X_c-m=V+g+\lambda>0\) makes its norm ordinary.
Now remove \(1+T_4\) from the test norm before expanding
and remove its full norm from the scalar argument. Products
of \(T_4\) with the lower terms are killed since
\(5X_c+W>M,\ 6X_c+e-M=2(V+g)+\lambda>0\).
The remaining denominator estimates in \eqref{calc:126c} follow from
\(4X_c+2W-A>M,\ 4X_c+2W-B>M\).
This gives \eqref{calc:196f} without assuming ordinary precision
on \(T_4(x_a)\).

On the closed ideal the cube is trivial by \(3Y_-+W>M\),
and \(T_4\) is ordinary there since
\(4Y_-=k_d-\epsilon-b_0>k_d/2\). Its contribution in
\eqref{calc:196f} is \(\psi_E(-\Xi y)\), trivial on \(v y>Y_+\)
by \(4Y_++B-k_d=b_0-\epsilon\ge0\).
Thus open translations select \(x_a\) modulo the closed
ideal in both integrals. These ideals are dual for the
polar form by \(Y_-+Y_+=M-W\). The ordinary law beyond
\(M-W-X_c\) gives the conductor as in \eqref{calc:148a}.
Apply the localization argument in Step~2 of
Proposition~\ref{calcs:D3.2} with centre \(x_a\) and
\(\eta=\Xi\). Since \(z_E x_a=d_1r_d\), its centred phase is
exactly \(\Psi_E^0\) of \eqref{calc:196e}. Thus the extra factor
after the centre values \eqref{calc:196f} is \(1/\Psi_E^0(-\delta)\).

\proofstep{5}{Linear arguments and polar terms}\hypertarget{proofstep:4833862}{} 

We claim
\begin{equation}\label{calc:196g}
\fitmath{.86\linewidth}{\begin{aligned}
 v\left(T\delta-\sum_i\delta_i\right)&>a_1+\epsilon/2,\\
 v\left(T(r_d\delta)-\sum_i r_i\delta_i\right)&>a_2+\epsilon/2 .
 \end{aligned}}
\end{equation}
For the first test on \(v y\ge-A-a_1-\epsilon/2\)
in \(D\), and for the second on \(v y\ge-A-a_2-\epsilon/2\).
Then \(y/z_E,\ r_d y/z_E\), respectively, reach \(Y_-\),
since their lower bounds are \(m/2-\epsilon/4\)
plus \(\sigma/2,\lambda/2\), respectively.
For each line the fourfold orders of \(y/(\beta+z_i)\)
and \(r_i y/(\beta+z_i)\) are at least
\(h_i-u-\epsilon+3\sigma_i+\lambda_i\) and
\(h_i-u-\epsilon+\sigma_i+3\lambda_i\), with the local
gaps as in \eqref{calc:194f}. Thus \eqref{calc:194c} applies with allowance \(u\).
By \eqref{calc:196d} and \eqref{calc:194c} the resulting pairings are ground
norm phases on \(N_D y\). We compare the following two pairs
of coefficients, one pair for each pairing.
\begin{equation*}
\fitmath{.987\linewidth}{\begin{aligned}
  &\Tr_H\frac{d}{P(-d)}
  &&\text{and}\qquad \sum_i\frac{z_i}{P_i},\\
  &\Tr_H\frac{d\,N_{E/H}r_d}{P(-d)}
  &&\text{and}\qquad \sum_i\frac{z_i N_D r_i}{P_i}.
\end{aligned}}
\end{equation*}
In the second pair replace the norms by \(d^2,z_i^2\),
with precision \(\ge e\) by \eqref{calc:127d} and the scalar choice.
The projections \(S_1,S_3\) of the first derivative in
\eqref{calc:196b} agree with the two traced coefficients modulo
orders \(>3D_0+2u,\ >D_0+2u\), respectively. These
precisions suffice since \(4v y\) is at least
\(-3D_0-u-\epsilon,\ -D_0-u-\epsilon\), respectively.
Duality proves \eqref{calc:196g}. The errors are above the respective
midpoints and pair trivially with both sums.

Finally \(v(z_D N_{E/D}\delta)=-A-\epsilon/2\).
By the norm conversion in \eqref{calc:196b}, \eqref{calc:196d} and transitivity,
\begin{equation*}
\fitmath{.987\linewidth}{\psi_D(z_D N_{E/D}\delta)
      =\psi_F\left(\frac{N_D z_D\, N_{E/F}\Xi}
                              {K\,N_HP(-d)}\right)
      =\psi_F\left(K\,\frac{(P_0+n_d^2)n_d}{N_HP(-d)}\right).}
\end{equation*}
Indeed \(N_Dz_D\equiv P_0+n_d^2\) to relative order
\(>2\epsilon\) by \eqref{calc:139c} and \eqref{calc:127d}. Thus \eqref{calc:196b} and
the two polar laws give exactly
\begin{equation}\label{calc:196h}
\fitmath{.86\linewidth}{\Psi_E^0(-\delta)
             =\prod_i Q_\theta^0(-\delta_i)Q_0(-r_i\delta_i).}
\end{equation}
This identifies the unsquared values, including their signs.

\proofstep{6}{Cancellation of the norm and cubic phases}\hypertarget{proofstep:4836333}{} 

Write \(N_a=T_4(x_a)\), \(X_d=\mathcal H(-d)/P(-d)\).
We have
\begin{equation*}
\fitmath{.987\linewidth}{v N_a,\ v X_d\ge2e-2\epsilon,\quad
 v(N_a-X_d)\ge2e-\epsilon,\quad
 v(N_a-Cd^2/P(-d))\ge 4X_c+2\Gamma .}
\end{equation*}
We use \eqref{calc:127d}, \eqref{calc:194d} and the odd excesses in \eqref{calc:192b}.
In the ratio \((1+X_d)/(1+N_a)\) the increment exceeds
\(M/2\), and \(4X_c+2e-\epsilon-M=2(V+g)+\lambda>0\).
Thus \(\xi\chi_H\) evaluates this quotient by the additive
phase at \(d(X_d-N_a)\), including the scalar since the
norm of the increment has order \(>M\). The last bound
allows substituting \(Cd^2/P(-d)\), since
\(4X_c+2\Gamma+B-k_d=2(V+g+\lambda)+\epsilon>0\).
The cubic at \(x_a\) gives \eqref{calc:125b} by \(\Gamma>2u\)
and \(\Gamma=e-B/2>f\) in this range. Its agreement
with the scalar list follows from \eqref{calc:125c} and
\(\Gamma+B/2=e,\ D_0+e>A+3f\) as in \eqref{calc:192a}.
The constant projection change is killed by \(\kappa\)
since \(2e-2\epsilon>2B\), also after integral reduction
in the scaled quadratic basis.

Use the combined derivative transfer at the start
of \eqref{calc:196a} and \eqref{calc:196h} in the normalized
comparison \eqref{calc:170c}--\eqref{calc:170e}, retaining the actual
supplements. To verify the divisor when \(q\ne0\), put
\[
 D_q=\frac{K_D(\theta\chi_D,\beta+q)}
                {G_D(\beta+q,u_D+u_q)},\qquad
 S_q=\frac{\theta(1+\beta/q)}{\Lambda(1+\gamma/q)}
                 \frac{r(q)}{r(\beta+q)} .
\]
Here \(r(q)=\Delta_D(q)\), and \(h_3\) is the cubic
coefficient of \(\mathcal H\). The upper scalar calculation
of \eqref{calc:168b}, before linearizing the norm quotient, gives
\[
 S_q=\psi_F(h_3)D_q\,\chi(1+X_q).
\]
Indeed the scalar Gaussian in the denominator is the
actual scalar integral by the closed midpoint choice.
The trace difference is \(h_3\), and the quotient of
the two endpoint norms is \(1+X_q\). Hence in the
orientation of \eqref{calc:170e} the scalar norm ratio from
\(\mathcal U\) and the two repeated endpoints give
\[
 \frac{\chi_H(1+X_d)^{-1}\chi(1+X_q)^2}{S_q^2}
   =\frac{\psi_F(-2h_3)}{D_q^2\,\chi_H(1+X_d)} .
\]
Tracing \eqref{calc:167c} at \(d\) gives the constant
\(2h_3\) in the numerator exponent.
Thus \(D_q^2\) is precisely the supplement in the actual
reference and the remaining inverse character combines
with \(\xi(1+X_d)^{-1}\) as above. For \(q=0\) the
two zero shifts below contribute no supplement. Above,
the trace factor \(\psi_F(2h_3)\) and the ground
determinant at \(n\) are those of \eqref{calc:170e}.
Signed descent gives the required comparison.

Together with Proposition~\ref{calcs:D4.11}, this settles the
remaining interval \eqref{calc:194i} without a dominating scalar.
For scalar translates, \eqref{calc:192i} and these two comparisons
leave only
\(0<\sigma=h-D_0<u,\ B>2\epsilon,\ 0<h-t\le\epsilon=u-\sigma\).
\end{proof}

\begin{proposition}[All dominating scalars at maximal first break]\label{calcs:D4.13}
For a strict pair of first break \(2e\) and odd \(s>12e\),
all signed quadratic tests agree throughout the scalar orbit.
In particular, the remaining central range
\begin{equation}\label{calc:197a}
\fitmath{.86\linewidth}{M=h>\max(D_0,t),\qquad 0<g=h-D_0\le u,\qquad
               \epsilon=u-g,\qquad B>2\epsilon
}
\end{equation}
requires no further lower bound on \(h-t\).
\end{proposition}
\begin{proof}
Retain \eqref{calc:196a}. We use \eqref{calc:170a} with the actual square
of the translated source root, keeping the two scalar endpoints
at \(q\) in the divisor. Work first with the full numerator
\(Q(X)=N_H(X+d)\), \(d=q+c\), and put
\begin{equation*}
\fitmath{.987\linewidth}{\begin{gathered}
 n_d=N_Hd,\qquad J_d=P_0+n_d^2,\qquad
 \mathcal V(n_d)=n_d/J_d,\qquad m=M-A,\\
 X=(e-\epsilon)/2,\quad Y=(M-W)/2,\quad
 \rho=\epsilon-2(e-B),\qquad z_E=\beta+d,\quad
 z_D=\beta+N_{E/D}r_d .
 \end{gathered}}
\end{equation*}
Here \(r_d\) is chosen by \eqref{calc:127d} or \eqref{calc:127f} directly at \(d\).
The full list contributes the extra \(\psi_F(K\mathcal V(n_d))\)
by \eqref{calc:195a} in the proof of Proposition~\ref{calcs:D4.11}, since \(v(\Tr_H d)\ge-M+B\).
The two terms of \(J_d\) have different valuations. As there,
\begin{equation}\label{calc:197b}
\fitmath{.86\linewidth}{N_D z_D\equiv J_d,\qquad N_H P(-d)\equiv J_d^2
                   \quad\text{to relative order }>2\epsilon .}
\end{equation}
Indeed \(d^2/(-n_d)\) agrees with one to precision \(B\),
and signs cost \(e\). The norm of \(r_d\) has the same
precision as in Proposition~\ref{calcs:D4.11} by \eqref{calc:127d} or \eqref{calc:127f}.

\proofstep{1}{The second minor at the centre}\hypertarget{proofstep:4840206}{} 

We use \(x_*=L/z_E\) from \eqref{calc:127b} and \eqref{calc:192c}. Write \(x^\circ=x_a\)
if \(B<e\), \(x^\circ=x_b\) if \(B=e\), as in \eqref{calc:186f}.
Then
\begin{equation}\label{calc:197c}
\fitmath{.86\linewidth}{\begin{gathered}
 v(x_*-x^\circ)\ge V_0=(m-r)/2,\quad
 vT_2(x^\circ)\ge 2X+e=m+e-f>M/2,\\
 vT_2(x_*)\ge m+\min(e-f,e-B).
 \end{gathered}}
\end{equation}
The first two bounds are \eqref{calc:192c} and its product estimate.
The pure error minor has order at least \(2V_0+\Gamma=m+e-B\).
The polar has order at least \(X+V_0+W-B=m+f/2+e-B>M/2\).
Thus \(qN_H T_2(x_*)\) can be tested on \(x_*-x^\circ\)
alone, since its remaining polar also gains \(B>\epsilon\).
If \(\rho<0\) this phase is one, both at the centre and on
\(v y\ge Y\) by \(2Y+\Gamma=m+e-B+r/2\).

Let \(\rho\ge0\). In particular \(B\ge e-\epsilon/2\).
Choose the quadratic norm representative \(w_q\in H\) at \(q\)
from \eqref{calc:130b}, with \(v w_q=-M/2-B\). Choose \(r_{w_q}\)
as for \(r_d\) and put
\begin{equation*}
\fitmath{.987\linewidth}{\eta=d_1r_{w_q},\qquad \delta=\eta/z_E,\qquad
 v\delta=m/2-\rho/4,\qquad D_\eta=\max(r,\rho/2).}
\end{equation*}
We claim
\begin{equation}\label{calc:197d}
\fitmath{.86\linewidth}{\psi_F(qN_H T_2(y))=\psi_E(\eta y)
                  \qquad(2v y\ge m-D_\eta).}
\end{equation}
Indeed \(vT_2(y)\ge m-D_\eta+\Gamma>(M-B)/2\), so \eqref{calc:130b}
gives \(\psi_H(w_q T_2(y))\). Replacing \(w_q T_2(y)\)
by \(T_2(r_{w_q}y)\) has margin at least \(f-\epsilon/2-D_\eta>0\)
by \eqref{calc:127d} or \eqref{calc:127g}, using \(2f-e>u,\ r\le e/2\).
In \eqref{calc:148h} the norm to \(D\) has margin at least
\(A-B-\epsilon/2-D_\eta>0\), and the norm of the trace to \(H\)
has margin at least
\(2A-3B-\epsilon/2-D_\eta+r>0\), by \(D_\eta-r\le\epsilon/2\).
The trace to \(D\) reaches \eqref{calc:131f} by the first margin and
the additional trace gain. This proves \eqref{calc:197d}.

Also \(\psi_E(\eta x^\circ)=1\). At \(B=e\) both
\(r_{w_q},r_d\) belong to \(D\), and all terms in \(x_b\)
are sums of products from \(D,H\) of constituent order
\(\ge X\). Trace gains \(A+B\), leaving margin
\(B-f/2-\rho/4>0\). At \(B<e\) the numerator of
\(\eta x_a\) is \(d_1^2 r_{w_q} r_d\) with
\(r_{w_q} r_d\in RH\). Expand \(1/z_E\) geometrically.
On each term trace first to \(RH\) on the \(D\)-factor,
gaining \(f\), then to \(F\) gaining \(e+r\). The margin
is \(r-f/2-\rho/4=(e-f)/2-\epsilon/4>0\).
It follows from \eqref{calc:197c}--\eqref{calc:197d} that the centre contributes
\(\psi_E(-\eta x_*)\) from the second-minor norm.

\proofstep{2}{Translation and evaluation of the residual character}\hypertarget{proofstep:4842787}{} 

For \(\rho\ge0\) put
\(Y_\pm=Y\pm\max(0,\rho-r)/4 .\)
For \(\rho<0\) use \(Y_\pm=Y\), \(\eta=\delta=0\).
At the centre and on \(v y\ge Y_-\) the quotient of the
actual integrand by the formal Gaussian \(\Psi_E\) is \eqref{calc:192g}.
Here \(2Y_-=m-\max(r,\rho)/2\) and \(Y_->X\).
At the centre the test second minor is ordinary by \eqref{calc:197c}
and \(B>2\epsilon\). On the ideal its margin is at least
\(2\Gamma+B-\epsilon-\max(r,\rho)>0\).
The first trace is ordinary by \eqref{calc:148d} and \(Y_-+W-B>(M-B)/2\).
The test fourth term is ordinary by \(8X+B>M\).
Retain its full scalar norm as in \eqref{calc:192g}. The estimates
there for the other terms still hold, using
\(5X+W>M,\ 6X+e>M,\ 8X+B>M\) and
\(vT_2\ge m-\epsilon/2\) on both sets. In particular
the ground second coefficient is ordinary by the
decomposition through \(D\) and its gain \(e\).
No comparison of \(8X\) with \(t\) is needed.

On the closed ideal the cube vanishes by \(3Y_-+W>M\),
and the fourth term by
\(4Y_-+B-M=B-\epsilon-\max(r,\rho)>0\).
The second-minor norm gives \(\psi_E(-\eta y)\) by \eqref{calc:197d}
or the strict case following \eqref{calc:197c}. This is one on
\(v y>Y_+\), since \(v\delta\ge Y_-\).
Step~2 of Proposition~\ref{calcs:D3.2} now selects \(x_*\)
modulo the closed ideal. Its denominator is
\(\Psi_E(-\delta)\psi_E(-\eta x_*)\), so the centre factor
\(\psi_E(-\eta x_*)\) cancels and \(1/\Psi_E(-\delta)\) remains.
For \(\rho<0\) this is one. For \(\rho\ge0\) we have
\begin{equation}\label{calc:197e}
\fitmath{.86\linewidth}{{1/\Psi_E(-\delta)
      =\psi_D(z_D N_{E/D}\delta)
      =\psi_F\left(\frac{C^2\alpha^2 q^2}{KJ_d}\right).
       }}
\end{equation}
To verify the first equality, both \(\delta\) and \(r_d\delta\)
are sums of products from \(D,H\), times a fixed element of
\(RH\) at \(B<e\), or of \(D\) at \(B=e\).
At \(B<e\) their traces to \(D,H\) consequently gain at least
\(r=B/2,\ f+\Gamma=A-B/2\), respectively, on each product.
At \(B=e\) they gain \(B,A\). In particular the source trace
of \(\delta\) is ordinary, the test trace exceeds \(M/2\),
and \(T_1(r_d\delta)\) has positive order. The trace of
\(r_d\delta\) to \(D\) reaches \eqref{calc:131f} and its \(d_1\)-phase
is trivial, with margin at least \((B-f-\rho/2)/2>0\).
Both \(T_2(\delta)\) and \(T_2(r_d\delta)\) have gain \(e\)
over twice the respective orders. At \(B<e\) apply \eqref{calc:127d}
successively at \(w_q,d\), using \(2\Gamma\ge e\). At
\(B=e\) use the product estimate of \eqref{calc:148d}.
Thus \(dT_2(\delta)\) and \(T_2(r_d\delta)\) are
interchangeable in the phase, each with margin
\(B-f-\rho/2=e-f-\epsilon/2>0\).
Splitting the source square and using \eqref{calc:148h} as in \eqref{calc:196e}
now gives the first equality even when \(r=0\).

For the second equality the argument has order
\(-A-\rho/2\). We use \eqref{calc:196b}'s norm conversion and \eqref{calc:197b}.
By \eqref{calc:130b}--\eqref{calc:130c}, \(N_H w_q\) agrees with \(-\alpha q\)
to relative order \(\ge B\). Hence
\begin{equation*}
\fitmath{.987\linewidth}{N_{E/F}\eta=C^2 N_H N_{E/H}r_{w_q}
             \equiv C^2\alpha^2 q^2
                     \quad\text{to relative order }>2\rho}
\end{equation*}
by \eqref{calc:127d} or \eqref{calc:127f} and \(f>2u\). This proves \eqref{calc:197e}.

\proofstep{3}{Odd powers in the constant projection}\hypertarget{proofstep:4846205}{} 

Write \(X_d=\mathcal H(-d)/P(-d)\). In the scaled quadratic
basis \(1,c^{-1}\) we can replace \(P(-d)\) by \(J_d\)
and \(d^2\) by \(-n_d\) to relative precision \(>2\epsilon\).
The odd terms in \(X_d\) start at order \(2e-\epsilon\),
the even term at \(2e-2\epsilon\). On projecting
\(d=q+c\) to its constant part, the contribution of \(c\)
gains \(B\) by the quadratic equation. Thus the change
of \(G_P\ell_P\) in \eqref{calc:170c}--\eqref{calc:170d}, divided by its old value,
is, modulo orders \(>2B\) and up to signs in the additive
phase,
\begin{equation*}
\fitmath{.987\linewidth}{h_2\mathcal V(n_d)+\frac{q(h_1+h_3n_d)}{J_d}.}
\end{equation*}
Indeed the inverse component of the old polynomial has
relative order \(>2\epsilon\), and reduction in the scaled
basis is integral. Both summands are ordinary for \(\kappa\).

The even term gives the factor of Proposition~\ref{calcs:D4.11}. The odd term
is killed for \(\rho<0\). Otherwise, in the relative
polynomials of \eqref{calc:192b},
\(h_1=-\Tr_R(\delta_R\bar n_R)\) and
\(h_3=-\Tr_R\delta_R\). As
\(N_R(n_R+n_d)\equiv J_d\) to relative order \(\ge e\),
the odd phase is
\begin{equation}\label{calc:197f}
\fitmath{.86\linewidth}{\psi_R\left(\frac{\alpha q\delta_R}{n_R+n_d}\right)
   =\psi_F\left(\frac{\alpha^2 q^2 C^2}{KJ_d}\right).}
\end{equation}
For this equality the argument of \(\psi_R\) has order
\(-e-\rho\). Divide by the norm representative at one
in \(R/F\) and use \eqref{calc:130b}, valid by \(\rho<e/2\).
Its norm agrees with \(-\alpha_R\) to precision \(e>2\rho\).
Finally \(C\equiv N_R\delta_R\) through relative order
\(2u\) by \eqref{calc:194d}, and \(K=\alpha_R N_R\delta_R\).
This proves \eqref{calc:197f}, exactly the additional phase \eqref{calc:197e}.

\proofstep{4}{Norm and cubic comparison at the centre}\hypertarget{proofstep:4848009}{} 

At the centre \(v T_4(x_*),v X_d\ge4X\) and
\(v(T_4(x_*)-X_d)\ge 4X+\epsilon\) by \eqref{calc:192c}, \eqref{calc:194d}
and the substitutions in Proposition~\ref{calcs:D4.11}. Indeed the mixed gains
are \(W-B,p'+\Gamma=A-B\), the pure gain is \(2p'\),
and at \(B=e\) the further pure gain is \(4f-2e\),
all \(>\epsilon\). Thus the quotient of these two unit
arguments is ordinary for \(\xi\chi_H\) with coefficient
\(d\), since \(4X+\epsilon>M/2\). The denominator costs
nothing by \(8X+\epsilon>M\). We use \eqref{calc:196a}'s cancellation of
the scalar norm ratio, with the two endpoints at \(q\).

For the fourth norm at precision \(M-B-4X\) and for the cube,
the proof of Proposition~\ref{calcs:D4.11} applies at \(d\). For clarity, in the
only additional substitution, \eqref{calc:194g} when
\(d_*=\epsilon+2r-B\ge0\), testing \eqref{calc:127b} on its indicated
ideal also kills \(qN_H T_1\) by \(A+r-2B>d_*/2\).
Thus \eqref{calc:197b} gives the same pure factor
\(\psi_F(\mathcal V(n_d)N_Da'/\alpha)\), with the zero
convention for \(d_*<0\). Together with the even projection
it gives exactly the list factor by \eqref{calc:194h}. The odd projection
has already been accounted for by \eqref{calc:197e}--\eqref{calc:197f}.
The remaining additive and formal terms cancel by \eqref{calc:170e}
and \eqref{calc:196a}, and signed descent is \eqref{calc:189e}.

Combining \eqref{calc:192a}, Proposition~\ref{calcs:D4.11}, Proposition~\ref{calcs:D4.12} and \eqref{calc:197a}, all signed
quadratic tests throughout the scalar orbit hold at first
break \(2e\) for odd \(s>12e\).
\end{proof}

\begin{lemma}[A common scalar-list calculation for relative blocks]\label{calcs:D4.14}
Let \(I/2<f<I\), \(0\le V<f\),
\(D_0=I+3f+V>3I\), \(A=I+f\), and \(u=I-f-V\),
and assume \(v_F(2)\ge I\). With the genuine relative trace
displacement and the scalar matching, formal comparison, and
reference formulas, the scalar and list calculations of
\eqref{calc:192a}, \eqref{calc:195a}, \eqref{calc:196a}--\eqref{calc:196b},
and \eqref{calc:197a} apply with \(I\) in place of the first
trace gain \(e\). Their joint comparisons use the stated
test ranges with \(B\le I\); the cases \(B>I\) require
separate joint estimates.
\end{lemma}
\begin{proof}
\proofstep{1}{Displacement bounds from the first trace gain}\hypertarget{proofstep:4850237}{}  The calculation here uses \(I\) for the first trace gain and \(f\) for \(l/4\), with \(I/2<f<I\). Assume \(D_0=I+3f+V>3I,\ 0\le V<f,\ A=I+f,\ u=I-f-V\). The conditions at \(u>0\) give
\(2f-I>u,\qquad 3u<I,\qquad 2u<f,\qquad I-V=f+u.\)
The displacement is the genuine relative trace change in \eqref{calc:192b}. Its degree-two term has excess \(2f+2V\), with the mixed summand gaining at least \(I-V\) more. Both odd excesses are at least \(A+V\) by the trace from \(R\). Only \(v_F(2)\ge I\) is needed here. This argument checks the indicated implications under the scalar matching, formal comparison, displacement and reference formulas.

For \(g>u\) use the exterior list as in \eqref{calc:192a}. In quartic grades \(4g\) is odd, so \(4g>4u\) gives \(4g\ge4u+2\) when \(u>0\). The decomposition \eqref{calc:107q} at an even grade \(n\equiv2\bmod4,\ n\ge8g\) then has both odd gaps above \(u\). When \(u<0\) all shifts qualify. For the two choices \(h'<D_0-u\) and \(h'>D_0+u\), respectively, the lower bounds for
\(2L-J,4L+w-N,2L+L'+w-N,2L+2L'+4I-N\)
are
\begin{equation*}
\fitmath{.987\linewidth}{(2V,4V+2,2V+1,4V+1),\qquad
 (2z'-1/2,4z',2z'+1/2,4z'+1),\quad z'=h'-I-3f>I-f .}
\end{equation*}
Thus equality is allowed only in the first comparison. The substitutions in \eqref{calc:131f} gain \((l+1)/2\) in the representative and four times that in its norm by \(4I\ge l+1\). The gap conditions give \(4L'>4h'\) and put \(X_{t'}\) above both \(2I\) and \(h'/2\). For the value and derivative transfer the margins, before the strict increase from the list, are \(V\) and \(\min(V,2V)\) for \(u>0\), using weight at least \(u\). At \(u<0\) the smaller excess is \(A+V\), and the additive margin at weight zero is \(I-f\). This also checks the external transfer in Proposition~\ref{calc:200} including \(I\) half-integral.

For \(0<g\le u\), write \(\epsilon=u-g\). We use only \eqref{calc:196a}, \eqref{calc:196b} for the scalar factors, irrespective of \(B\), whether \(q=0\) or a scalar dominates. This dispenses with the separate repeated-line computation \eqref{calc:194e}, \eqref{calc:194f}, \eqref{calc:195a} and the intermediary restrictions on \(g,\epsilon\). In particular no square root has to be recovered. Choose all scalar square approximants in \(R\), with relative precision \(I\) in the square and in the relative norm. The resulting second-minor error gains \(2I\), enough even on \(Y_-\) because \(I-f-\epsilon/2>0\). The fourth-norm adjoint \eqref{calc:194c} is valid with allowance \(u\) since \(2u<I,\ u<f\). In \eqref{calc:194d} the relative trace is strictly positive by \(2f-I>u\), and its mixed coefficient error has gain \(I-V>2u\). The two steps in the fourth-norm adjoint give a minus sign from the outer norm representative, harmless at precision \(2u<I\). Equivalently take \(K=\alpha_R N_R\delta_R\) throughout. Combine \(\mathcal H-N_D(d_1)X^2\) before additive transfer. The remaining margin is \(2V+g\).

For \eqref{calc:196a} retain the full fourth character at the centre until taking its quotient with the displaced scalar. The quotient increment has order at least \(2I-\epsilon_i>h_i/2\), and its denominator has margin \(2(V+g_i+\lambda_i)>0\). On the residual ideal the fourth norm is ordinary and is represented by \(\rho_{z_i}\). Translation by \(-\delta_i\) in the centred Gaussian gives exactly the reciprocal quadratic value in \eqref{calc:196a}. The polar product in \eqref{calc:196b} follows by Hasse differentiation through degree two. More explicitly the constant coefficient of the second derivative divided by the list includes \(P_0(z_i^2+z_j^2)\) in addition to the desired numerator for each pair. The term \(P_0(S_2 S_0+S_1^2)\) cancels these terms, including the diagonal correction. This is valid for signed multiplicities since fourth powers have no derivatives of degrees one and two in the truncation, while the two original quadratic values have fourth power one. Weighted substitution \(X\mapsto X(1+Z)\) justifies differentiation also at negative valuations.

Here is a shortcut for every \(B>2\epsilon\). The sums \(\sum\delta_i,\sum r_i\delta_i\) pair trivially with the two closed test ideals of \eqref{calc:196g}. In fact those pairings use only \eqref{calc:194c}, not the construction of \(\Xi\). By the first derivative the two ground coefficients can be replaced by
\begin{equation*}
\fitmath{.987\linewidth}{\Tr_{H/F}(d/P(-d)),\qquad
 \Tr_{H/F}(d^3/P(-d))}
\end{equation*}
to orders \(>3D_0+2u,\ >D_0+2u\). The trace adds \(B\), so after multiplying by \(N_D y\) the orders are at least
\begin{equation*}
\fitmath{.987\linewidth}{4M-k_d+B-3D_0-u-\epsilon=2\sigma+B-2\epsilon,\qquad
 4M-3k_d+B-D_0-u-\epsilon=2\lambda+B-2\epsilon .}
\end{equation*}
Both are positive. By closed-ideal duality the sums lie strictly beyond the respective midpoints. Thus only the polar product survives. Since \(d^2/(-n_d)\) agrees with one to order \(B\) and the intermediate polynomial coefficients gain at least \(I>2\epsilon\), \eqref{calc:196b} reduces to
\begin{equation*}
\fitmath{.987\linewidth}{\psi_F\big(Kn_d/(P_0+n_d^2)\big).}
\end{equation*}
This proves exactly the list identity required in Proposition~\ref{calcs:D4.11}, \eqref{calc:197a} and also for the uses in Proposition~\ref{calcs:D4.20} with \(B>I\). The two scalar endpoints in the divisor stay in place.

\proofstep{2}{Joint calculation for \(B\le I\)}\hypertarget{proofstep:4855639}{} Assume \(B\le I\).  For \(g>u\) the residual lattice in \eqref{calc:192c} works. In \eqref{calc:127b} test above \((M-A)/2\), keeping the two \(H\)-norm representatives in \eqref{calc:186f} when \(B=I\). The second-minor replacement gains \(2I-B>A-B\) for \(B<I\), or at least \(\min(r+\min(f,I-r),2f-r)\ge f=A-B\) for \(B=I\). This includes split and unramified composita, where the trace-one choice in \eqref{calc:127f} is integral. The pure fourth gain \(2(f-r)\) exceeds the requirement \(2f-B+u-g\). For \(B=I\) the additional fourth-power error gains \(4f-2I>2f-I+u-g\). The cubic gain exceeds its requirement by \((V+\sigma)/2\), with a strict centre improvement when \(V=\sigma=0\). The estimate \(4(f-r)+2V-u\ge5f+3V-3I>0\) supplies the remaining eighth-degree bound.

For \(0<g\le u,\ B\le2\epsilon\), use \eqref{calc:196d}--\eqref{calc:196h}. To check the adjoint directly, a trace-one \(\zeta\) has order \(-B/4\) since the quadratic trace ideal at this grade is the unit ideal and drops at the next grade. In \(y=a+b\zeta\) the two terms have order at least \(Y_-\). The mixed gains \(\Gamma=I-B/2,\ W-B\) exceed \(2u\). With the notation of \eqref{calc:196d}, expanding \((p'-p_dV_\zeta)(p'-p_d\bar V_\zeta)\) gives the stated quadratic identity. The precision losses are controlled by \(I-B>\epsilon,\ 2I-2B>2\epsilon\). This gives \(N_{E/F}\Xi\) including its leading digit. At the centre divide out the actual fourth character first, since \(8X_c\) need not exceed \(M\). The errors have margins \(5X_c+W-M>0,\ 6X_c+I-M=2(V+g)+\lambda>0\). At the residual ideal the adjoint applies because \(\epsilon+b_0-B\le2\epsilon\). Its open and closed cutoffs are dual by \(Y_-+Y_+=M-W\). The two first-derivative pairings above now give \eqref{calc:196g} instead of vanishing, and the extra norm in \eqref{calc:196e} equals the second-derivative polar factor by norm transitivity. This proves the unsquared identity \eqref{calc:196h}. The centre displacement quotient is ordinary with denominator margin \(2(V+g)+\lambda\), and the projected constant change is invisible by \(2I-2\epsilon>2B\).

For \(0<g\le u,\ 2\epsilon<B\le I\), the only new pure fourth deficit in \eqref{calc:194g} is \(d_*=\epsilon+2r-B\). If it is nonnegative then \(r>\epsilon,\ 2(f-r)>d_*\) and \(A+r-2B>d_*/2\), also for \(B=I\) by \(2f-I>u\). These are the strict margins needed to retain just the norm representative \(\Delta\) there. Its norm precision \(\ell=r/2\) becomes at least \(2r>2d_*\) after \(N_D\), and \(d_*<B/2\) permits the final quadratic adjoint. In \eqref{calc:194h} the closed test at \((B-\epsilon)/2\) is ordinary when \(d_*\ge0\) and trivial when \(d_*<0\), since in the latter case \(2r<B-\epsilon\). The odd norm terms have positive margin \(A-3B/2-\epsilon/2\). Thus the even projection and this pure fourth phase multiply to the displayed list value, retaining \(P_0+n_d^2\) in the denominator.

For a dominating scalar the additional norm of the second minor has deficit \(\rho=\epsilon-2(I-B)\). At \(\rho\ge0\) apply \eqref{calc:197d} with \(D_\eta=\max(r,\rho/2)\). The substitution and norm margins are bounded below by \(f-I/2-\epsilon/2>0\) and \(2f-I-\epsilon>0\). In particular the translated Gaussian cancels the centre character, leaving \(1/\Psi_E(-\delta)\). The two trace tests in \eqref{calc:197e} use \(B-f-\rho/2=I-f-\epsilon/2>0\), including \(r=0\) where the approximation lies in \(D\). Conversion via \(N_{E/F}\eta\) gives \(C^2\alpha^2q^2/(KJ_d)\) with \(C=N_Dd_1\) here only. Independently the odd projection is the trace of \(\alpha q\delta_R/(n_R+n_d)\) at order \(-I-\rho\) in \(R\). The norm adjoint at one applies by \(2\rho<I\) and gives the very same phase. At \(\rho<0\) both contributions vanish. This checks \eqref{calc:197a} with the two actual references. The cases \(B>I\) still require their own joint estimates.
\end{proof}

\begin{proposition}[Dominating scalars below the test break]\label{calcs:D4.15}
For a strict pair with breaks \(i<b'\) and odd \(s\), every
signed test agrees on the scalar orbit, including for dominating
scalars, under the first bound of Proposition~\ref{calcs:D4.9},
\[
 s>\max(10e,4(i+b')).
\]
\end{proposition}
\begin{proof}
We retain both norm coefficients in the average of \eqref{calc:181b}.
Their sum recovers the restriction of the source character to
the intermediate quadratic field.

Keep the reduction of Proposition~\ref{calcs:D4.9}. It remains to treat
\(M=h>\max(D_0,t)\), \(P=M-2B\le2C\). Thus \(M>3B\),
\(P>B\), and \(M>2I+4C\). We use \(D/R/F,\ H/F,\ E=DH\)
as there, and put \(J=RH\). The trace gains of \(D/R,R/F\)
are \(C,I\), those of \(E/J,J/H\) are \(C/2,I/2\), and
that of \(J/R\) is \(B-I/2\), by \eqref{calc:155c} and transitivity.
Write \(E_2=e_{2,D/F}\), \(T_2=e_{2,E/H}\), and
\begin{equation*}
\fitmath{.987\linewidth}{\begin{gathered}
 z=\beta+q,\quad Q=z^2+pz+n,\quad V=\alpha z/Q,\quad
 T=M-t,\quad R_0=2C-P,\quad P_0=B-A+I/2,\\
 X=P/2,\quad Y=(M-A)/2,\quad W=B+A/2,\quad
 L_D=B-A/2,\quad d=4B-M-A,\quad
 D_1=(4B-M-I)/2=P_0+R_0/2 .
 \end{gathered}}
\end{equation*}
The inequalities \(P>A,\ I<C,\ 0\le R_0<C-I\) follow from
\(P>M/3>(2I+4C)/3\) and \(P\le2C\).
We shall use
\begin{equation*}
\fitmath{.987\linewidth}{d<P_0,\quad 2P_0>I+R_0,\qquad
           D_1<\min(2P_0,L_D,B).}
\end{equation*}
These follow from \(P>B\), \(P+2B>2I+4C\) and
\(L_D=P_0+C/2\). In particular \(B>A\).

Let \(\delta_R,\alpha\) be raw ordinary coefficients of
\(\omega_{D/R},\kappa=\omega_{H/F}\), of orders
\(-2C-I,-2B\). Put \(Z=N_{D/R}z\), \(Q_R=Z+n\).
Throughout, \(\equiv_r\) for two nonzero elements denotes
agreement to relative order strictly greater than \(r\).
We have
\(Q\equiv_{R_0} Q_R ,\)
by the relative trace gain \(C\), \(v p\ge-t+B\) and
\(e\ge B>C\). First,
\begin{equation}\label{calc:198b}
\fitmath{.86\linewidth}{\mu(1+V)=\psi_R(\delta_R\alpha q/Q_R).}
\end{equation}
Indeed the error in replacing \(Q\) by \(Q_R\) is killed by
\eqref{calc:182f}, and products of order-\(P\) increments are killed
too. The summand \(\alpha\beta/Q_R\) is a sum of odd
powers of \(\beta\) modulo orders \(>2C\): expand about the
dominant ground term and use \(\beta^2\equiv -N_{D/R}\beta\)
to relative order at least \(C\) and
\(v(q\Tr_{D/R}\beta/q^2)>C\).
Thus this summand contributes one by the odd-line argument
of \eqref{calc:193f}. For the remaining summand in \(R\), the ratio
\(\mu=\theta/\Lambda\) on principal units of \(R\) is
\(\omega_{D/R}\). Indeed \(b'>2i\) since \(C>I\), and
\(s-2i>4b'\), so the relative compact coefficient can be
taken at the true arithmetic coefficient by \eqref{calc:134b}.
Equation \eqref{calc:130i} kills \(R^\times\) and the relative central
character is the determinant. Compatibility at this same
coefficient follows by the scalar comparison and compact
separation as in \eqref{calc:137c}. Now \(P>C\) gives \eqref{calc:198b}.

\proofstep{1}{The averaging character}\hypertarget{proofstep:4862887}{} 

Take the average on
\(v y'\ge U=Y-D_1/2.\)
Whether \(d\ge0\) or \(d<0\), the argument of \eqref{calc:181b} or
\eqref{calc:182d} works with this \(D_1\) through constancy modulo
\(v>X+D_1/2\): the required inequalities are
\(D_1\ge d,\ 2P+2D_1+I=M,\ L_D>D_1\).
The averaging lattice is inside that precision since
\(Y-X=L_D\). On it the source trace is ordinary, including
its scalar pullback by \(2P_0>D_1\), and the test trace
is ordinary by \(B>D_1\). The test second minor may remain.
Consequently the inverse formal phase there is
\(\psi_D(z N_{E/D}y')\,\psi_H(c T_2(y')) .\)
Indeed the formal phase is quadratic, and the two polar
terms from these norms vanish by \(2U+W>M\). In \(T_2\)
the term \(N_{J/H}\Tr_{E/J}y'\) is killed by
\(2U+C+B-t=B-I-D_1+T>0\). Thus take representatives \(L,L_c\)
for the two additive characters
\(\psi_D(zN_{E/D}y')\), \(\psi_J(cN_{E/J}y')\).
Signs of the norm phases are immaterial here, since
\(e\ge B>D_1\) and \(2U+I/2+B-t=P_0-D_1+T\).
The selected class has centre
\begin{equation}\label{calc:198c}
\fitmath{.86\linewidth}{y_c=(L+L_c)/(z+c),\qquad
       vL=-M/2-B,\quad vL_c=vL+(P_0+T)/2.}
\end{equation}
The representatives come from \eqref{calc:130b} as in \eqref{calc:159c}.
Their domains require respectively \(2U>M-A-L_D\)
and \(2U>t-B-I/2-C/2\), both strict by \(D_1<L_D\).
Write \(a_D,a_J\) for raw ordinary coefficients of
\(\kappa\circ N_D\) and \(\omega_{D/R}\circ N_{J/R}\)
respectively, of orders \(-2B,-B-I/2-C\).
By \eqref{calc:130b}--\eqref{calc:130c} in the two extensions,
\begin{equation}\label{calc:198d}
\fitmath{.86\linewidth}{N_{E/D}L\equiv_{D_1}-a_D z,\qquad
     N_{E/J}L_c=-a_Jc(1+O(C/2)),}
\end{equation}
where \(O(v)\) has order at least \(v\).
Here and below the raw forms of the norm identities follow
by multiplying the coefficient by a generator of the
normalizing ideal before \eqref{calc:130b}, and dividing the resulting
representative by the same generator. For the second identity
one needs only the additive norm formula, valid at all heights
by the digit construction in \eqref{calc:130b}.

\proofstep{2}{The two norm coefficients}\hypertarget{proofstep:4865013}{} 

Choose \(R_0/2<\eta<\min(P_0,C/2)\).
Let \(a_1\) represent \(\psi_R(\alpha N_{D/R}x)\).
Then
\begin{equation}\label{calc:198e}
\fitmath{.86\linewidth}{v(a_D-\alpha-a_1)>-2B+D_1,\qquad
     v a_1=-2B+P_0,\qquad N_{D/R}a_1\equiv_{R_0}-\delta_R\alpha.}
\end{equation}
For this take \(\eta\) sufficiently close to \(R_0/2\)
that \(2C-I>2\eta\). Test \(\kappa\circ N_D\) on
\(v x>B-I/2-\eta\), inside its ordinary range since
\(\eta<C/2\). The trace and second minor are ordinary
for \(\kappa\), the third and fourth terms have order
\(>2B\), and the trace-norm term of the second minor is
killed by \(2C-I>2\eta\). Indeed \(2\eta<C<B-I\) by
\(2P_0>I+R_0\). Thus the only two linearizers are
\(\alpha\) and \(a_1\), with \eqref{calc:130b} valid on this ideal.
Duality gives gain \(P_0+\eta>D_1\) relative to \(\alpha\);
\eqref{calc:130c} gives relative norm precision \(C>R_0\).

Similarly
\begin{equation}\label{calc:198f}
\fitmath{.86\linewidth}{N_{J/R}a_J\equiv_{R_0}-\delta_R\alpha.}
\end{equation}
Test \(\omega_{D/R}\circ N_{J/R}\) on \(v x>C-\eta\).
Its trace term is killed by \(B-I/2-C=P_0>\eta\),
and the norm term is ordinary since \(2(C-\eta)>C\).
Thus \(a_J\) agrees to relative order \(\ge\eta\) with
the representative of \(\psi_R(\delta_R N_{J/R}x)\);
the latter is valid since \(2\eta<B-I/2\). Taking norms
gains \(\min(2\eta,\eta+B-I/2)>R_0\).
By \eqref{calc:130c} the norm is \(-\delta_R\) times a raw ordinary
coefficient of \(\kappa\circ N_{R/F}\) to relative precision
\(B-I/2\). This coefficient agrees with \(\alpha\) to
relative precision \(B-I>R_0\), by testing on \(v x>B\).
This proves \eqref{calc:198f}.

\proofstep{3}{Summing the two norm corrections}\hypertarget{proofstep:4866696}{} 

Set \(U_c=N_{E/D}y_c\). Modulo orders \(>P+D_1\),
\begin{equation}\label{calc:198g}
\fitmath{.86\linewidth}{U_c=V+u_1+u_2,\qquad
       u_1=a_1 z/Q,\qquad u_2=N_{E/D}L_c/Q.}
\end{equation}
Indeed the cross trace gains \(L_D>D_1\), and changing
the signs from \eqref{calc:198d}--\eqref{calc:198e} costs \(e>D_1\).
Here \(v u_1=P+P_0,\ v u_2=P+P_0+T\).
In \(Q_\nu(U_c)\) all polars with the new terms vanish by
\(2P+P_0+A>M\). The untwisted part is ordinary at the changes
since \(P+P_0>Y\), and their scalar traces are ordinary too.
The only surviving terms are therefore
\begin{equation*}
\fitmath{.987\linewidth}{\frac{Q_\nu(U_c)}{Q_\nu(V)}
  =\psi_F\big(q(E_2(u_1)+E_2(u_2))\big)
  =\psi_R\big(q(N_{D/R}u_1+N_{D/R}u_2)\big).}
\end{equation*}
For the last step \(2(P+P_0)+I=M-R_0\) and
\(2C-I>R_0\) kill both norms of traces. Moreover
\begin{equation*}
\fitmath{.987\linewidth}{N_{D/R}u_1\equiv_{R_0}-\delta_R\alpha Z/Q_R^2,\qquad
 N_{D/R}u_2\equiv_{R_0}-\delta_R\alpha n/Q_R^2 .}
\end{equation*}
The first is \eqref{calc:198e}. For the second apply transitivity to
\(N_{E/R}L_c=N_{J/R}N_{E/J}L_c\) and use \eqref{calc:198d}, \eqref{calc:198f}:
The precision \(C/2\) in \eqref{calc:198d} becomes at least \(C>R_0\).
Thus the quotient is exactly \eqref{calc:198b}, since \(Z+n=Q_R\)
and signs at deficit \(R_0<e\) are immaterial.

If \(d\ge0\), the two cubic expressions in \eqref{calc:181b} may
still be evaluated at \(L/(z+c)\), since the change of
the centre gains \((P_0+T)/2>d/2\). Its norm agrees
with \(V\) to relative order at least \(P_0>d\), enough
in the doubled argument of \eqref{calc:181b} by \(2P+A+d=M\).
If \(d<0\) these expressions were already absent.
Hence the arithmetic quotient acquires exactly the factor
\(\mu(1+V)\), matching the compact unit since
\(Q_\Gamma(V)=Q_\nu(V)\mu(1+V)\). All remaining comparisons
are unchanged from Proposition~\ref{calcs:D4.9}.
\end{proof}

\section{Strict pairs and the relative coefficient}\label{sec:group-D4.16}\runningguide{Part \thepart\quad\S\thesection\qquad Strict pairs and the relative coefficient}

We return to strict pairs. In the induced range the relative
coefficient can be read from the transported polynomial. Its
compact analogue requires the corresponding quadratic refinement.

\subsection{The induced range and the lower bound}

\begin{proposition}[Strict pairs with a common relative coefficient]\label{calcs:D4.16}
Every strict-pair source satisfies all signed tests on its
scalar orbit when \(s\) is odd and
\[
 s>\max(10e,4b'+2i).
\]
For \(s>10e\), this is equivalent to the relative Swan
bound \(s-2i>4b'\). The assertion also covers \(i/2\ge b'/4\).
\end{proposition}
\begin{proof}
We adapt the proof of Proposition~\ref{calcs:D4.15} to the weaker bound
\(D_0>4C+I\), allowing \(I\) to exceed \(C\).

As in Proposition~\ref{calcs:D4.9} reduce to \(s<16e\), so \(C<e\), and use
\(I<2C,\ D_0>3I,\ D_0>2A+(b'-i)/2\). Thus
\(D_0>K=\max(b',\lceil w/2\rceil)\), and Proposition~\ref{calc:131}, \eqref{calc:137b},
\eqref{calc:182f} apply at the true arithmetic coefficient.
The relative block is induced by \eqref{calc:140b}, \eqref{calc:134b}, with
the same relative coefficient. We use Proposition~\ref{calcs:D3.50} and Proposition~\ref{calcs:D3.6}
to assume a ramified induction with \(3B\le t<4B\),
\(M\le4B\).

For \(B\le F_*\), apply the proof of \eqref{calc:184a}. Its uses of
\(D_0>3e\) are supplied by \(D_0>4C+I>3F_*\ge3B\)
and \(C<e\). In detail \(B\ge M/4>C+I/4\), the source
unit has order \(M-2B>2C\) or higher, and
\(M+I>4B\). The expansion \eqref{calc:184e} uses
\(M>4C+I\) and \(M>3F_*\); the substitution \eqref{calc:184f}
and the four rows of \eqref{calc:184d} use the same inequalities
and \(I<2C\). These are the original strict margins,
also when the test reaches its last possible break.

Take \(B>F_*\). All the comparisons in Proposition~\ref{calcs:D4.9} after
\eqref{calc:193f}, including the endpoint \(M=3B\), use
\(M+B\ge4B>4C+2I\), \(D_0+A-f>4C+I\),
\(M>2A\) and \(B>F_*\), which still hold.
For the kernel and the finer average it suffices to treat
\(P=M-2B\le2C\). Now
\(P\ge B>F_*>\max(C,I),\qquad P>(4C+I)/3 .\)
On either odd line the two perturbations of \eqref{calc:118c}
at the true midpoint have margin at least \(P-A+I=P-C>0\)
by keeping the second-minor gain \(I\). The norm phase
has margin at least \(D_0+P-4F_*>P-I>0\) by
\(v d_1\ge-F_*\) from \eqref{calc:182f}; the cubic dies since \(P>I\).
In the parity argument of \eqref{calc:193f} it is enough to work
modulo orders \(>2C\) by \eqref{calc:182f}, and
\(P+B,\ P+A,\ 2P\) all exceed \(2C\).
Thus the same kernel holds for \(q=0\).

For \(q\ne0\) retain \eqref{calc:198b}--\eqref{calc:198g}. When \(I>C\),
use \eqref{calc:136a} in \eqref{calc:198b}. Its correction kills \(U_D^{2i}\),
which suffices since \(P>I\). No assertion on all
principal units of \(R\) is required. The estimates
replacing those before \eqref{calc:198b} are
\begin{equation*}
\fitmath{.987\linewidth}{3R_0<2C-I,\quad 2P_0>R_0,\quad
 B-I>R_0,\quad
 d<P_0,\quad D_1<\min(2P_0,L_D,B).}
\end{equation*}
Indeed \(R_0=2C-P\), \(2P_0-R_0=M-4C-I>0\),
and \(B-I=P_0+C-I/2\). More explicitly,
\[
 L_D-D_1=(C-R_0)/2,\qquad
 D_1-d=P-B+(I+2C-P)/2>0 .
\]
For the change of centre in \eqref{calc:198g} the two margins are
\[
 2P+P_0+A-M=P_0-d=P-B+I/2>0,\qquad
 2(P+P_0-Y)=P-C>0 .
\]
Thus the polar vanishes and the changes are ordinary even
when \(P\le A\). No inequality between \(A,B\)
is needed when \(d<0\), by the second calculation of
\eqref{calc:182d}. For \eqref{calc:198c} the discarded norm of the trace still
has margin \(B-I-D_1+T=C-I/2-R_0/2+T>0\).
In \eqref{calc:198e}--\eqref{calc:198f} choose \(\eta\) sufficiently close to
\(R_0/2\) from above that
\(\eta<P_0,\qquad 2\eta<\min(C,2C-I,B-I).\)
These bounds give the required ordinary and trace
estimates, including \(3(B-I/2-\eta)+A>2B\) for the
third term of the quartic norm. In \eqref{calc:198g} the sharp
trace-norm margin is \(2C-I-R_0>0\). Thus the two
additional norm terms still sum to \eqref{calc:198b}, and odd
tame descent gives the comparison.
\end{proof}

\begin{corollary}[The induced range at maximal relative break]\label{calcs:D4.17}
At maximal relative break \(b'=4e\), every signed test
agrees on the scalar orbit whenever
\[
 12e+2i<s<16e,\qquad s\text{ odd}.
\]
No separate boundary comparison at \(u=I\) is required.
\end{corollary}
\begin{proof}
The stated range is precisely \(D_0=4e-u\) with
\(0<u<e-I\), as in \eqref{calc:191a}. The proof of
Proposition~\ref{calcs:D4.3} retains the middle coefficient in
\eqref{calc:199b}, establishes the ordinary group
\eqref{calc:199c} from the scalar endpoints, and
uses both trace norms in \eqref{calc:199d}.
There is therefore no separate comparison at \(u=I\).
\end{proof}

\begin{proposition}[The comparison below the last source break]\label{calcs:D4.18}
In the induced scale of \eqref{calc:189f}, put
\(I=i/2\), \(C=b'/4\), \(B=j/2\), and \(D_0=s/4\).
For odd \(s>10e\), the signed test and all scalar translates
agree if
\[
 I<C,\qquad B<C+I/2,\qquad D_0>2C+I+\max(B,C).
\]
For the boundary case, take \(l=4C\) to be the least
arithmetic relative break. The same conclusion holds for odd
\(s>10e\) when \(I<C\), \(D_0=3C+I\), and \(B\le C\).
Here the compact relative break may exceed \(l\).
\end{proposition}
\begin{proof}
Take a strict pair and put \(A=I+C\). We adapt the
calculation of Corollary~\ref{calcs:D4.17} to a relative break that need
not be maximal. In the first case \(s-2i>3b'\), so \eqref{calc:140b}, \eqref{calc:134b} retain the same
relative break in the induced presentation. Also
\(D_0>3I\) gives \eqref{calc:137b}. By Proposition~\ref{calcs:D4.16} we may assume
\(s-2i<4b'\), so the relative displacement is \eqref{calc:149b}.
Take \(u=4C-D_0\), possibly negative. The source bounds
of \eqref{calc:191a} and Corollary~\ref{calcs:D4.17} hold with \(C\) in place of \(e\):
the actual \(v_F(2)\) is at least \(C\), and in the
source tower the trace gains are \(I,C\). It suffices
that \(v a\ge-2C\). For \eqref{calc:191b} use the norm calculation
after \eqref{calc:175j} on \(v y>-A/2\), since \(C>I\) makes the
relative trace positive. The error in the representative
gains \(C/2\) relatively and thus \(C\) in its norm.
With \(u<C-I\) the trace calculation \eqref{calc:199b}, the scalar
calculation through \eqref{calc:191h}, and the norm relation are
unchanged. The argument of Corollary~\ref{calcs:D4.17} therefore gives the
comparison for \(B\le C\), since it uses only an upper bound
on \(u\).

For \(C<B<C+I/2\) write \(b_0=B-C\). We record the
precision changes. We have
\begin{equation*}
\fitmath{.987\linewidth}{0<b_0<I/2,\quad M\ge D_0>2C+B+I>3B,\quad
    r=B-I/2<C,\quad 2\ell=r,\quad \Gamma=I/2.}
\end{equation*}
In \eqref{calc:199c} one can use the earlier threshold
\(m'_0=D_0-2B>C\), since \(2m'_0>D_0-A\).
On the lower odd line the formal perturbation still has
margin \(m'_0-A+I=m'_0-C>0\), keeping the second-minor
gain \(I\). Above use \(h\ge D_0+m'_0\), which still
gives the strict localization bound there. For the two
supplements the lower margins are now
\(4D_0-4C-2I-6B,\ 2D_0-2C-I/2-3B\), and the upper
ones use \(D_0+m'_0>4C+2I\). The displacement below
has margin at least \(D_0-4B+m'_0>0\), and above
\(2m'_0>2C,\ m'_0+A>2C\) suffice. This proves \eqref{calc:199c}
on every unit of order at least \(m'_0\).

For \eqref{calc:191i} use \eqref{calc:174e}, since \(p'=C-r>0\) and
\(A+r>2B\). Of the four norm gains the only new one
is \(2p'\), which exceeds \(2I-B+u\) by
\(2C-B-I-u>0\). The cube still uses \(u<C-I\).
In \eqref{calc:191j} now \(m=M-2C,\ vZ\ge m-b_0\) and
\(vU\ge m-b_0\). The gain of the error above \(m\)
is at least
\(\min(C-B+\ell,2C-r-I,C,M-2C-2I)\);
each exceeds \((4C-M)/2\) and after adding \(B\)
exceeds \(4C-M\). On the middle ideal
\(2Y_J+\Gamma=M-C-B+\ell>M/2\).
The expansion of \eqref{calc:191k} remains valid. The three
quantities \(3X+W-B,\ 4X,\ m-b_0+(M-B)/2\)
exceed \(2C+b_0\) and \(M/2\) by \(M>2C+B+I\),
and \(4Y_J+B>M\) by the same inequality.
The five higher-degree estimates use \(M>3C+I,\ W\ge A>B\).
The test term \(Z\) is ordinary and its products are
killed by \(2(m-b_0)>M-B\); over the ground
\(m-b_0+B=m+C>2C\). These checks give \eqref{calc:191k}.

For \eqref{calc:199d} the deficit is now \(\rho=2C+2B-M\).
When \(\rho\ge0\) we still have \(B-I>\rho\),
\(C>\rho\), and \(v_F(2)\ge B>I+\rho\), the last being
the bound needed in squaring the minor. The interval for
\(\eta\) is unchanged. The trace-norm representatives are
valid by \(A+r-2B>0\), and \(C-\ell\ge\ell\).
The gain when replacing the squared argument is at least
\(\min(\Gamma+2\ell,W-B+\ell)=\min(B,C+I/2)>I+\rho\).
The approximation in \eqref{calc:191f} here holds through order
\(2B\): the relative norm precision costs order \(m+C>2B\),
the norm of the relative trace costs \(m+2C-I>2B\),
and the quadratic displacement term has order at least
\(2M-4C-2I>2B\). Thus \eqref{calc:199d} still holds.

Finally \(M>3B,\ A>B\) give the two compact unit estimates
with \eqref{calc:199c} at \(m'_0\), and
\(2(M-2B)+D_0-2C>M\) gives the companion estimate for
the second minor. In the constant projection keep the middle
coefficient as in \eqref{calc:199d}, since \(C,B>\rho\) and the
\(h_2\) term gains at least \(\min(C,M-2C-2I)>\rho\)
over \(m\). The same cancellation and tame descent complete the first case.

\proofstep{1}{Equality at the least arithmetic break}\hypertarget{proofstep:4878170}{} 

After the odd tame reduction let \(l=4C\) be the least
arithmetic relative inducing break. At \(D_0=3C+I\) we have
\(S=s-2i=3l\), so \(l\) is odd, \(C<e\), and in
fact \(B<C\) since \(2B\) is integral. This includes the
relative primitive block after the reduction. The compact
relative break can exceed \(l\). The compact trace and norm
are still \(p_0+\delta_R,Y\) by \eqref{calc:149b} over \(R\), and
the compact break is at least \(l\) by \eqref{calc:140b} and the
relative trace bound. Thus \eqref{calc:130i} applies on this compact
side, since \(l>2i\). All uses of the enhanced construction
have \(D_0>3I\).

We now adapt the first case to \(u=4C-D_0=C-I\).
First take the exact presentation of \eqref{calc:191c} with
\(\operatorname{wt}J>0\). In \eqref{calc:191d} every squared summand
before tracing has weight strictly above \(D_0\) by
the depth gap of that line. This applies also to \(d\)
and every doubled product. Hence the errors after the
square substitutions have order \(>D_0+C=4C+I\).
In differentiating the even part one may likewise use
the strict bound since \(J\) has positive weight. In
particular \(v j_0>D_0,\ v j_1>3D_0\). The only possible
equalities in the comparison \eqref{calc:199b}, including the error
from \(h_2/X\) in the companion variation, now have
positive margin. The norm transfer in \eqref{calc:191h} has margin
\(4(C-I-u)+4\operatorname{wt}J>0\) in quartic grades.

We use \eqref{calc:122c} on \(v x>C/2\), so that \(4v x>D_0-A\).
All points needed in \eqref{calc:191g} lie there. In fact with
\(X=(M-A-C)/2\) the centre has order
\(\ge X+(M-h)/2\) for scalar height \(h\), and
\(\max(D_0,h)=M\) with \(D_0\ne h\).
The residual ideal starts at \((M-A)/2\).
In \eqref{calc:191f} the quadratic displacement term has order
at least \(2M-4C-2I+2(M-h)>2C\), with the same bound
using the height of \(d\) for the test.
In the centre substitutions of \eqref{calc:191g} the possible
equalities \(M-4X=A,\ M-A-3X=C/2\) occur only when
\(M=D_0\). Then the two centre arguments gain \((M-h)/2>0\)
over \(X\), giving strictness in both. The trace times
second minor is included as in Corollary~\ref{calcs:D4.17}. This proves
\eqref{calc:191g}. In \eqref{calc:199c} use the open ideal \(v x>A=D_0-2C\).
Both odd lines now have strict gap \(>A\), in particular
the upper height exceeds \(4C+2I\). All the margins of
\eqref{calc:199c} are strict there. This suffices for the companion
transport by \(\operatorname{wt}J>0\), and for the
compact differential by \(B<C\).

For \eqref{calc:191i} use the same \(X\) with
\(\lambda=M+v d\). When \(M=D_0\), \(\lambda>0\)
and \(p'=C-r>0\). Hence both centres have order
\(\ge X+\min(p',\lambda)/2>C/2\). At \(M>D_0\) one
already has \(X>C/2\). The fourth and cubic comparisons
are therefore strict also at \(M=D_0\), since the
required fourth gain decreases by \(\lambda\) and the
cubic difference contains two centre factors. The same
strict increase at \(M=D_0\) supplies \(4v x>2C\)
and \(2v x>(M-A)/2\) on both stationary sets. The
second-minor and residual inequalities remain strict by
\(B<C\) and \(C-B+\ell>(C-I)/2\) when \(B>I\),
or \(C-B\ge C-I\) otherwise. The norm step \eqref{calc:199d}
is used only when a scalar dominates, hence \(M>D_0\)
and \(\rho=2C+2B-M<B-I,\ I+\rho<C\).
The remaining projection uses \(v X_d\ge M-2C\),
with strict improvement when \(M=D_0\) from the positive
powers of \(d\) in \(H_*\). The references of \eqref{calc:191m}
and signed descent give the comparison at the boundary.
\end{proof}

\subsection{Transport of the polynomial and compact refinement}

\begin{lemma}[Polynomial transport and the joint phase below the relative gain]\label{calcs:D4.19}
Assume \(I<C\), let \(v_0=D_0-3C-I\), and suppose
\(v_F(2)\ge\max(B,C)\). In either range
\[
 B<C+I/2,\quad v_0>\max(B-C,0),
 \qquad\text{or}\qquad v_0=0,\quad B<C,
\]
the genuine polynomial phase of \eqref{calc:199b} and the
two-term norm identity of \eqref{calc:199d} give the individual
signed phases in the comparison. The source scalar and list
calculations extend beyond these test ranges only when the
required square-approximation precision after tracing is supplied.
\end{lemma}
\begin{proof}
Keep the single polynomial phase \eqref{calc:199b}
and the two-term norm identity \eqref{calc:199d}
throughout. Put
\(b_+=\max(B-C,0)\) and \(v_0=D_0-3C-I=C-I-u\).
The ranges just proved are \(B<C+I/2,\ v_0>b_+\), or
\(v_0=0,\ B<C\); throughout \(v_F(2)\ge\max(B,C)\).

For \(B\le C,\ v_0>0\), the proof of \eqref{calc:191a} applies with
source trace gains \(I,C\) whenever the genuine displacement
has been specified. It needs only \(u<C-I\), including
\(u\le0\): the proof-level error in \eqref{calc:191d} is at least
\(D_0+C\), and the remainder bounds in \eqref{calc:199b} retain
\(\operatorname{wt}J>0\). More explicitly,
\eqref{calc:118b} gives the quotient-list norm exponent
\(-N_D(d_1)J(\beta)/\beta\), whose traced order is at least
\(v_0+\operatorname{wt}J>0\), also at \(v_0=0\).
If \(u<0\), then
\(\rho=2C+2B-M\le u<0\), so the last norm phase is already
trivial. For \(C<B\), Proposition~\ref{calcs:D4.18} supplies the compact ordinary
threshold \(D_0-2B\), the bound
\(vZ\ge M-2C-(B-C)\), and the strengthened \eqref{calc:191f} precision.

In the active norm range \(\rho\ge0\), those estimates give
\(B>I+\rho,\ C>\rho,\ v_F(2)>I+\rho\).
Thus the same adjoints and the same signs in \eqref{calc:199d} apply.
If \(\rho<0\), its additional second minor is killed as well,
because
\(4B-M-I=\rho+2(B-C)-I<0\).
At \(v_0=0\), use the open ordinary ideal and the positive
centre gaps established in the boundary case of Proposition~\ref{calcs:D4.18}.
The norm step is needed only for a dominating scalar, when \(M>D_0\).

For localization, compare each integral in its own translated
coordinate as in \eqref{calc:191g}. For the final projection retain the
middle coefficient \(+T\) and subtract the zero test input
as in \eqref{calc:191m}. These conventions preserve the individual signed
phases. The source scalar and list portions require no bound
on \(B\) beyond the square-approximation precision after tracing
used in \eqref{calc:191d}; a use outside the displayed test range must
supply that precision separately.
\end{proof}

\begin{proposition}[Smaller first break with smaller relative gain]\label{calcs:D4.20}\label{calc:200}
After the common odd tame reduction, let \(i=2I\) be the
first break and \(l=4f\) the least arithmetic relative
inducing break, using \(l=(s-2i)/3\) for a primitive relative
block in the original scale. If
\[
 I<e,\qquad f<I,\qquad s/4>4e-I,
\]
then every signed test agrees on the scalar orbit. Both signs
of \(2(I+f)-s/4\) are allowed.
\end{proposition}
\begin{proof}
Work in the scale of \eqref{calc:189f}. Let \(R/F\) be the first
field, and put \(D_0=s/4\) and \(e=v_F(2)\), the actual
absolute index. For an induced relative block over \(R\)
with \(s-2i>3l\), we have \(l=b'\) by \eqref{calc:134b}.
As in \eqref{calc:192a}, least breaks scale under the odd tame reduction,
and the construction and the lower moves are those of Proposition~\ref{calcs:D2.16}.
The choice of a least relative field already made before a
lower twist can be kept, since twisting commutes with induction
and is invertible.

Write
\begin{equation*}
\fitmath{.987\linewidth}{\Delta_e=e-I,\quad A=I+f,\quad u=2A-D_0,\quad V=D_0-I-3f .}
\end{equation*}
If \(D_0>2e+2f\) then \(V>0\) and \eqref{calc:190a} applies.
Otherwise \(u\ge-2\Delta_e\) and the least-break bound gives \(V\ge0\).
In particular
\(V+u=I-f,\qquad 2f-I>u+4\Delta_e,\qquad 3u+4\Delta_e<I.\)
Put \(U=u+2\Delta_e\ge0\). The last two inequalities imply
\begin{equation}\label{calc:200b}
\fitmath{.86\linewidth}{2U<f<I,\quad 2f-I>U,\quad I-V=f+u>2U,
   \qquad 3f+V>2I+4\Delta_e.}
\end{equation}
For the third inequality use \(f>u+4\Delta_e\). Also
\(3l\le s-2i<4l\), since \(2f>I+2\Delta_e\), and \(l<4e\)
is odd.

\proofstep{1}{Source comparison at trace gain \(I\)}\hypertarget{proofstep:4886729}{} 

In \eqref{calc:192b}--\eqref{calc:197a} use \(I\) in place of \(e\) as the trace gain
of \(R/F\) and as a lower bound for \(v_F(2)\). The latter
replacement only weakens estimates on multiples of two.
The polynomial comparison \eqref{calc:192b} uses \eqref{calc:149b}, the odd
relative break and the first trace gain, so holds with this
change. In the grade formulas \(4I=2i\) is even and \(2I=i\)
is integral, and \(4I\ge l+1\) since \(f<I\). Hence the
rounding in \eqref{calc:192a} is unchanged. In particular for \(u>0\)
the scalar and transfer calculations of \eqref{calc:192a}, \eqref{calc:195a} and
\eqref{calc:196a} all apply. For \(u<0\) every line is outside the
central interval. We use the list of \eqref{calc:167a} with positive
weight of \(J\), the same two rows of grades in \eqref{calc:192a}, and
\(h'<D_0-u\) below, \(h'>D_0+u\) above. The smaller excess
in \eqref{calc:192b} is now \(A+V\), strictly greater than
\(D_0-A=2f+V\), and the derivative bound is
\(>A\). Thus the additive transfer has margin at least
\(2A+V-D_0=I-f>0\), and the value and cubic transfers hold
as well. Here \(u=0\) is excluded by oddness.

The adjoint in \eqref{calc:194c}, the norm conversion in \eqref{calc:196b}, and
\eqref{calc:194d} hold with allowance \(U\) in place of \(\epsilon\).
Indeed \(2U<I\) and \(U<f\) give both domains of the two
successive adjoints. Their norm precisions are at least
\(I,2f\), respectively. For \eqref{calc:194d} use \(2f-I>U\) on
the closed test ideal, and the mixed gain \(I-V>2U\).
Thus with the notation \(C=N_Dd_1\) of \eqref{calc:196a},
\begin{equation}\label{calc:200c}
\fitmath{.86\linewidth}{C\equiv N_R\delta_R\equiv h_2
                   \quad\text{to relative order }>2U.}
\end{equation}
The compact differential \eqref{calc:154a} applies since \(4e-D_0<I\),
using the genuine compact source and its enhanced law.
In \eqref{calc:170b} the odd gain is at least \(A>e\), so the same
test projection applies. For \(B\le I\) the preceding
proofs now apply verbatim with the indicated change of trace
gain. For the equal-break row \(B=I\) the formulas of
\eqref{calc:127f}--\eqref{calc:127g} only require \(0\le r\le I/2\), including
split and unramified algebras. No strict decrease of \(r\)
is needed in \eqref{calc:194g}--\eqref{calc:197a}.

\proofstep{2}{Test breaks above the first trace gain}\hypertarget{proofstep:4889044}{} 

It remains to treat \(B>I\). Retain \(d=c+q\) and the notation
of \eqref{calc:196a}, allowing every positive gap \(g\), and write
\begin{equation*}
\fitmath{.987\linewidth}{a=B-I,\quad \epsilon=u-g,\quad r=I/2+a,\quad
 2\ell=r,\quad W=A+\ell,\quad \Gamma=I/2,\quad p'=f-r .}
\end{equation*}
Indeed \eqref{calc:148b} gives these values by
\(2f-I>u+4(e-I)\ge2(e-I)\), and
\(2f-r>\Gamma\). In particular
\begin{equation}\label{calc:200d}
\fitmath{.86\linewidth}{2p'>u+4(e-I)-2a,\qquad
   d_*=\epsilon+a,\qquad \rho=\epsilon+2a<U<I/2 .}
\end{equation}
Both towers are totally ramified. We use \(r_d\in RH\) from
\eqref{calc:127d}. The scalar list has the single extra factor
\(\psi_F(Kn_d/(P_0+n_d^2))\). For \(\epsilon\ge0\)
this is \eqref{calc:195a} since \(B>2\epsilon\), and for
\(\epsilon<0\) the displayed phase is one by its order
\(-2\epsilon\). Keep both endpoints at \(q\) in the divisor
as in \eqref{calc:197a} whenever a scalar dominates.

We use \(X,Y,X',x_*,x_a\) of \eqref{calc:192c}, \(m=M-A\), and set
\(V_0=(m-r)/2=X+p'/2\). We have
\begin{equation}\label{calc:200e}
\fitmath{.86\linewidth}{v x_*\ge X',\quad v(x_*-x_a)\ge V_0,\quad
 v T_2(x_a)\ge 2X+\lambda+I,\qquad vT_2(x_*)\ge m-a .}
\end{equation}
For the first two assertions repeat \eqref{calc:192c}, since
\(A+f-2B=2p'\) and the substitution of \eqref{calc:127d} has surplus
\(2\Gamma-(A-B)=I-f+a>0\). For the third use the product
estimate of \eqref{calc:148d} and \(2\Gamma=I\). The pure error gains
\(p'+\Gamma=A-B\) above \(2X\), and the polar has order
at least \(X+V_0+W-B=m+f/2-a>M/2\), using \(f>U\).
Also \(2Y+\Gamma=m-a+r/2>M/2\), since
\(\rho+\lambda=u-\sigma+2a\le U<r\).

The remaining estimates in \eqref{calc:126c} follow as in \eqref{calc:192a} and
\eqref{calc:197a}. Here are the precise changes. The centre second minor
is ordinary against the test since
\(2(m-a)+B-k_d=B-\rho>0\). For the fourth term
\(8X'-M=-u+2V+3\sigma+4\min(p',\lambda)\ge-u\),
so \(8X'+B>k_d\). Keep the full scalar on the fourth
norm, as in \eqref{calc:192g}. The ground second coefficient gains
\(I\) above twice the order by decomposition through \(D\).
The high degree bounds in \eqref{calc:192a} use
\(\Gamma\ge W-B-f,\ 2(W-B)\ge W-f\), still valid by
\(2f-I>2a\). In the products involving the extracted fourth
term the margin at \(6X+I\) is \(2(V+\sigma)\), strictly
positive if a scalar is present. The possible ground term
\(N_HT_2\) has order \(\ge M-\rho>M/2\) when \(q\ne0\),
and its product with the fourth increment is killed by
\(4X>U\). On \(Y\) the fourth term itself is killed by
\(4Y+B-k_d=I/2-\epsilon>0\). Thus the two translations
apply at \(Y\), retaining the second-minor norm at the
centre in the scalar case. For the cube the required gain
\((p'-V-\sigma)/2\) is unchanged, the square approximation
gains \(\Gamma>p'/2\), and projection uses
\(\Gamma+r=B\ge I,\ D_0+I>A+3f\).

\proofstep{3}{The two ground phases}\hypertarget{proofstep:4891961}{} 

For the fourth norm in the joint integral the same mixed
gains \(W-B,p'+\Gamma=A-B\) are strict, and the pure error
has deficit \(d_*\) in \eqref{calc:200d}. In the scalar case compare
the quotient of \(1+T_4(x_*)\) and \(1+X_d\) first as in
\eqref{calc:197a}. For \(\epsilon\ge0\) their arguments differ in order
\(\ge2I-\epsilon>M/2\) by \eqref{calc:200c}, \eqref{calc:200e} and \(2p'>U\).
For \(\epsilon<0\) the odd terms can be the smallest, of
order \(\ge2I-\epsilon>M/2\), and both arguments are
ordinary. At either sign \(8X+\epsilon-M=2(V+g)>0\).
For \(q=0\), the test displacement is ordinary by
\(2(2I-2\epsilon)+B-k_d=2(V+g+\lambda)+B-\epsilon>0\)
for the even term and \(2I-\epsilon>k_d/2\) for the odd.

If \(d_*\ge0\), apply the calculation of \eqref{calc:194g}. The test
at order \(m/2-d_*/4>Y\) works by
\begin{equation*}
\fitmath{.987\linewidth}{2\Gamma-(A-B)=I-f+a>d_*/2,\qquad
 A+r-2B=p'>d_*/2,\qquad r>d_* .}
\end{equation*}
In particular the trace norms vanish also when a scalar is
present. The norm of the resulting representative has
precision \(\ell\) over \(D\), raised to at least
\(\min(2r,I)>2d_*\) by \eqref{calc:139c}. Here and in \eqref{calc:197b} the
norms of the sums agree with \(J_d=P_0+n_d^2\) and \(J_d^2\)
to relative precision \(>2U\), since \(2\Gamma=I>2U\),
\(B>I\), and the mixed quartic gains are \(A,I,A\).
Thus the extra factor is again
\(\psi_F(\mathcal V(n_d)N_Da'/\alpha)\), with \(a'\)
the raw ordinary coefficient of \(\kappa_D\) of order
\(-A-r\).

For \eqref{calc:194h} test at \(v y\ge(B-\epsilon)/2\). This is in
the ordinary group of \(\kappa_D\) by \(B-\epsilon>r\),
and in the range of \eqref{calc:131f} by \(A>B+\epsilon\). The odd
terms are killed by \(2A>3B+\epsilon\), and the second
and fourth terms are ordinary by \(I>\epsilon,\ B>2\epsilon\).
The three representatives \(a',d(\alpha),\rho_\alpha\)
have orders at least \(-A-r\), and the difference tested
there has order \(>-A-r+d_*/2\) by duality. Taking quartic
norms thus gives relative precision \(>2d_*\) over four
times this lower bound, since \(I>2d_*\). By \eqref{calc:200c} and
the adjoints with allowance \(U\),
\begin{equation}\label{calc:200f}
\fitmath{.86\linewidth}{N_Da'/\alpha\equiv K+\alpha h_2
                              \pmod{v>-4A+2\epsilon} .}
\end{equation}
Indeed the leading order is now \(-4A-2a\). For \(d_*<0\)
the pure error is killed and both the even displacement
and the repeated-line phase are trivial since
\(2I-2\epsilon>2B\) and \(\epsilon<0\). This covers the
fourth norm and the even part of the constant projection.
The projection itself uses the precision \(>2U\) above,
which suffices for both \(2d_*\) and \(\rho\). For \(q=0\)
the odd powers gain \(B>\rho\) as in Proposition~\ref{calcs:D4.11}.

For \(q\ne0\) it remains to compare \(qN_H T_2\) with the
odd part of the projection. Both are trivial for \(\rho<0\).
Otherwise repeat \eqref{calc:197d}--\eqref{calc:197f} with \(x^\circ=x_a\).
Here \(r>\rho\) and \(D_\eta=r\), so the representative
is needed only for \(2v y\ge m-r\), which includes the
centre error in \eqref{calc:200e}. The domain of \eqref{calc:130b} holds since
\(m-r+\Gamma=M/2-\rho/2>(M-B)/2\). The three margins in
\eqref{calc:197d}, for the substitution, norm to \(D\), and norm of
the trace to \(H\), are
\begin{equation*}
\fitmath{.987\linewidth}{I-r-\epsilon/2,\qquad f-I/2-2a-\epsilon/2,\qquad
                    2f-I-3a-\epsilon/2 .}
\end{equation*}
They are positive by \eqref{calc:200b} and \(2f-I>u+4\Delta_e,\ u\ge-2\Delta_e\).
The product trace in \(\psi_E(\eta x_a)\) gains \(A+r\),
leaving the positive margin \(r-f/2-\rho/4\).
Consequently \eqref{calc:197e} applies with \(Y_-=Y_+=Y\). To check
its first equality, the gains on the two traces of the
products are \(r,f+\Gamma\). The second gives
\(vT_1(\delta)-M/2,\ vT_1(r_d\delta)\ge f/2-\rho/4>0\).
The two second minors gain \(I\) by \eqref{calc:127d}, so their common
margin is \(B-f-\rho/2=I-f-\epsilon/2>0\). The second
equality uses \eqref{calc:200c}, the precision \(>2U\) for both norm
denominators and the adjoint with allowance \(U\). The
argument in \eqref{calc:197f} has order \(-I-\rho\), and \(2\rho<I\)
is precisely the domain and precision required there. This
accounts for the odd part including its sign. The comparison
now follows from \eqref{calc:170e} and odd tame descent.
\end{proof}

\begin{lemma}[The compact refinement at deeper unit grades]\label{calcs:D4.21}
Let \(D/R/F\) have breaks \(4C>2I\), put \(A=I+C\),
and assume \(s\) is odd, \(D_0=s/4>3e\), and
\(D_0\ge I+3C\). For the genuine relative trace-change
presentation at \(\gamma\), let
\(\iota(a+b\beta)=a+b\gamma\) be the \(R\)-linear
identification with the arithmetic presentation. Put
\(m_0=D_0-2e\). Then
\begin{equation}\label{calc:201a}
\fitmath{.86\linewidth}{{Q_{\Lambda_*}(\iota x)=Q_\theta(x)\quad(vx\ge m_0),
       \qquad Q_\theta(x)=\psi_D(\beta x)/\theta(1+x).
          }}
\end{equation}
The compact refinement is defined in the same way at
\(\gamma\). In particular, the compact label is ordinary
in the following range.
\begin{equation}\label{calc:201b}
\fitmath{.86\linewidth}{\Lambda_*(1+x_*)=\psi_{D_*}(\gamma x_*)
          \quad(v x_*\ge m_0,\ 2v x_*+A>D_0).}
\end{equation}
The common-coefficient version holds on the additional
range \(vx>2C\).
\end{lemma}
\begin{proof}
Write \(\beta\) for the arithmetic coefficient ordinary
on the true midpoint of the inducing character \(\theta\).
We use a genuine compact presentation at \(\gamma\), with
label \(\Lambda_*\) on \(D_*=R[\gamma]\), whose relative
polynomials over \(R\) are
\begin{equation*}
\fitmath{.987\linewidth}{X^2-p_RX+n_R,\qquad X^2-(p_R+\delta_R)X+n_R,
           \qquad v\delta_R=-I-2C .}
\end{equation*}
Here \(\delta_R\) is a raw ordinary coefficient of
\(\omega_{D/R}\). For relative Swan \(S=s-4I<16C\)
use \eqref{calc:149b} over \(R\). At \(S>16C\) one may either
make this same trace change or retain the common coefficient.
Indeed the change then has relative excess
\(L=D_0-I-2C>(D_0-I)/2\) and is an ordinary relative
companion change as in \eqref{calc:149b}. The block construction \eqref{calc:137b}
uses the relative type at the chosen coefficient.
We give the proof with the trace change. For \(v x>2C\),
\(\omega_{D/R}\) kills the relevant units, so the same proof
applies to the common coefficient. Here \(m_0>e\), and
\eqref{calc:201b} includes the compact part of \eqref{calc:154b}
whenever its first line holds.

\proofstep{1}{The two valuation bases}\hypertarget{proofstep:4898895}{} 

The identification preserves valuation by parity and preserves
products up to an error of order \(\ge vx+vy+L\).
Here \(L\ge C>I/2\), by the two relative equations.
A trace comparison costs no more than this error and gains
\(I\) on tracing from \(R\). Explicitly
\begin{equation*}
\fitmath{.987\linewidth}{v(\Tr_{D_*}\iota x-\Tr_D x)
                     \ge vx+L+I ,}
\end{equation*}
by the relative trace difference \(b\delta_R\). The usual
trace gains on the two quartics are at least \(A\).
For the second minor, the relative norm changes by
\(ab\delta_R\), followed by a trace gain \(I\).
The norm of the relative trace changes with gain at least
\(\min(2L,L+C+I)\), including the pure change.
Thus the second-minor error is bounded below by
\begin{equation}\label{calc:201c}
\fitmath{.86\linewidth}{2vx+\min(L+I,2L).}
\end{equation}
Both \(L+I=D_0-2C\) and \(2L\) exceed \(4e-D_0\).
For the second use \(L\ge C\) when \(C>e/2\), and
\(L=D_0-I-2C>e\) otherwise.

On \(v x\ge m_0\) the two refinements have the exact polar
\(\psi_D(\beta xy)\) or its compact analogue, by the
ordinary law on the products and \(3m_0+A>D_0\).
The polars agree since
\(2m_0+L+I>D_0\). Also changing an input by relative
order \(\ge L\) leaves each refinement unchanged.
On the arithmetic side this follows from the true midpoint
and \(2m_0+L+A>D_0\). On the compact side it follows from
the enhanced grade \(v x>(D_0-I)/2\) and
\(2m_0+2L>D_0\). Thus one may compare the odd lines
\(\beta/z,z/\beta\) with \(\gamma/z,z/\gamma\) directly,
since the two inverses agree in the identification to
relative order \(L\).

For \(x\in R\) of order at least \(m_0\), the relative
central character gives
\(\Lambda_*(1+x)=\theta(1+x)\omega_{D/R}(1+x)\).
The corrections of \eqref{calc:130i} or \eqref{calc:136d} kill these units,
by \(m_0>I\). The quadratic character is ordinary
because \(m_0>C\), so its phase precisely accounts
for the trace change. This proves \eqref{calc:201a} on \(R\).

\proofstep{2}{Low and high scalar lines}\hypertarget{proofstep:4900928}{} 

Take a scalar of coefficient \(z\) and height \(h=-v z\).
Write \(P,P_*\) for the absolute polynomials and
\(P_*-P=h_3X^3+h_2X^2+h_1X\). Then
\begin{equation*}
\fitmath{.987\linewidth}{vh_3\ge-2C,\quad vh_1\ge-2D_0-2C,\quad
  v(h_2-N_R\delta_R)\ge-D_0-C .}
\end{equation*}
These are the two relative traces and the cross term in
the relative norm, by \(v p_R\ge-D_0+C\).

For \(h\le2e\) the arithmetic scalar shell at \(\beta+z\)
agrees with the untwisted one at \(\beta\).
Indeed on \(v y\ge(D_0-A)/2\) the scalar sees only
the trace. The trace is ordinary, the second minor has
order at least \(D_0-C>2e\), and the fourth norm has
order at least \(2(D_0-A)>2e\). Translation on the
corresponding open ideal selects this same closed ideal.
The coefficient bounds above give
\(v((P_*-P)(-z)/P(-z))>h\).
Thus the matched scalar endpoints give
\(\Lambda_*(1+z/\gamma)=\theta(1+z/\beta)\).
Their linear phases are both \(\psi_F(4z)\).
At nonpositive heights the same conclusion also follows
directly by the ordinary laws.

For \(h\ge 2D_0-2e>4e\) the arithmetic shell at \(\beta+z\)
equals that for the pure pullback \(\chi_D\) at \(z\).
Translation above \((h-I)/2\) selects
\(v y\ge(h-I-2C)/2>(D_0-A)/2.\)
Indeed above the translation cutoff the trace is ordinary
and all other scalar norm terms vanish, by \(h>4e\)
and \(2C>I\). On the selected ideal the source is
ordinary and its phase cancels exactly.

The remaining pure pullback is
\begin{equation}\label{calc:201d}
\fitmath{.86\linewidth}{\frac{\lambda_{D/F}w_D(\chi_D)}{w_F(\chi)^4}
          =\Delta_{D/F}(z)\,\psi_F(N_R\delta_R/z).}
\end{equation}
For this use
\(\Ind_D^F1=1+\omega_{R/F}+                   \Ind_R^F\omega_{D/R}\).
The left side factors as
\begin{equation*}
\fitmath{.987\linewidth}{\left(\frac{w_F(\chi\omega_{R/F})}{w_F(\chi)}\right)^2
             \frac{w_R(\chi_R\omega_{D/R})}{w_R(\chi_R)} .}
\end{equation*}
The first ratio is \(\omega_{R/F}(z)\) by \(h>4I\).
In the second compare both Tate integrals at the same
coefficient \(z\). Translations on \(v y>h/2\) select
\(v x\ge h/2-I>C\). Midpoint correction. At the closed boundary \(v x=h/2-I\) the trace can have order exactly \(h/2\) for even \(h\). In that case \(\chi\) need not be ordinary there. On the selected ideal write
\begin{equation*}
\fitmath{.987\linewidth}{T=\Tr_{R/F}x,\qquad
 R_\chi(T)=\chi(1+T)^{-1}\psi_F(zT).}
\end{equation*}
The pure pullback integrand is exactly
\(R_\chi(T)\,\psi_F(-zN_R x).\)
Indeed \(vT\ge h/2\), \(vN_R x\ge h-2I>h/2\), and \(v(T N_R x)>h\), by \(h>4I\). The factor \(R_\chi\) is unchanged by adding any increment of valuation \(>h/2\) to \(T\), by the ordinary law on that increment and the product estimate. The extra character contributes \(\psi_R(-\delta_R x)\). Complete the norm using \(a=\bar\delta_R/z\). We have \(v a=h-I-2C>h/2-I\) and \(v\Tr_{R/F} a\ge h-2C>h/2\), so translation by \(a\) preserves the selected domain and the entire remaining refinement. Explicitly
\begin{equation*}
\fitmath{.987\linewidth}{-zN_R x-\Tr_{R/F}(\delta_R x)
                 =-zN_R(x+a)+N_R\delta_R/z .}
\end{equation*}
This gives the phase in \eqref{calc:201d} and
the remaining outside factor is
\(\omega_{D/R}(z)=\Delta_{D/F}(z)\).

Set \(X_z=(P_*-P)(-z)/P(-z)\). We have
\begin{equation*}
\fitmath{.987\linewidth}{v X_z>h/2,\qquad
             zX_z+h_3\equiv N_R\delta_R/z\pmod{v>0}.}
\end{equation*}
Indeed \(P(-z)/z^4\) differs from one by order
\(\ge\min(h-D_0+A,2(h-D_0)+I)>2C\),
the linear term is killed by \(h-D_0>C\), and
\(h>D_0+C\) kills the mixed part of \(h_2\).
Also \(h+e>2I+4C\), using \(D_0\ge I+3C\) if
\(C>e/2\), and \(h>4e\) otherwise. Thus the phase
in \eqref{calc:201d} squares to one. It cancels the displacement
\(\psi_F(zX_z+h_3)\) in the matched upper scalar formula,
giving \(\Lambda_*(1+\gamma/z)=\theta(1+\beta/z)\).
The two traces of \(\gamma^2/z,\beta^2/z\) agree in
the character by the same bounds on
\(2h_3\Tr\beta,h_3^2,2h_2\) after division by
\(z\). This proves \eqref{calc:201a} on the two odd lines. Together
with \(R\) these span the indicated ideal additively
by the four valuation classes of
\(1,n_R,\beta,\beta^{-1}\). The polar comparison proves
\eqref{calc:201a}, and hence \eqref{calc:201b}.

\proofstep{3}{The compact differential}\hypertarget{proofstep:4905271}{} 

We use \(k,z,q,\alpha,p,n\) as in \eqref{calc:154a}, writing \(z_*\)
for the compact argument. Set
\begin{equation*}
\fitmath{.987\linewidth}{V=\alpha z/(z^2+pz+n),\qquad
 V_*=\alpha z_* /(z_*^2+pz_*+n),\qquad
 \omega=k-2B+2(t-k)_+ .}
\end{equation*}
The two arguments correspond to relative order at least
\(L\) in the chart by the unique dominant denominators.
They have order \(\omega\ge m_0\).
If \(A>H_*=4B-k-4(t-k)_+\), then \(2\omega+A>k\).
Consequently
\begin{equation}\label{calc:201e}
\fitmath{.86\linewidth}{\Gamma(1+V_*)=
    \psi_{D_*}(z_* V_*)\,\psi_F(q E_2(V)).}
\end{equation}
For \(q=0\) this is \eqref{calc:201b}. Otherwise \(k=h\),
the scalar trace is ordinary by \(\omega+A>k/2\),
and the second minor is ordinary by \(2\omega>k/2\).
The third and fourth terms are killed since \(3\omega>k\).
Equation \eqref{calc:201c} and the relative chart error give the indicated
second minor through order \(k\). Thus the full change in
\eqref{calc:154b} is exactly this additional scalar phase, with the
same assertion at \(V_*=\alpha/z_*\) for the zero test input
when the scalar dominates.

More generally, including \(A\le H_*\), we have the following equality of refinements.
\begin{equation}\label{calc:201f}
\fitmath{.86\linewidth}{Q_{\Gamma_*}(V_*)=Q_\nu(V),\qquad
       \nu=\theta\chi_D,\quad\Gamma_*=\Lambda_*\chi_{D_*}.}
\end{equation}
In fact \eqref{calc:201a} and the chart estimate give the two
untwisted values. When \(q\ne0\), \(M=h\) and
\(P=M-2B\ge m_0\). In the comparison of scalar norms,
the terms after the linear increment have differences
of order at least \(2P+\min(2L,L+I)>M\) by the absolute
companion comparison. The absolute coefficient change
has gain at least \(\min(2L,L+I)\) by the bounds preceding \eqref{calc:201d}
and \(D_0\ge I+3C\). In the ground trace the change
has order at least \(P+\min(2L,L+I)>M/2\), and its product
with the previous increment has order \(>M\).
Thus the scalar of the quotient gives just the change
of the linear phase. This proves \eqref{calc:201f}.

\proofstep{4}{Bounds for polar comparison and scalar lines}\hypertarget{proofstep:4907332}{} We verify the numerical bounds in \eqref{calc:201a} and \eqref{calc:207a}.  Write \(e_0\le v_F(2)\), \(D_0>3e_0,\ I,C\le e_0,\ D_0\ge I+3C\). Then \(m_0=D_0-2e_0>e_0\), \(L=D_0-I-2C\ge C\), and \(g=\min(L+I,2L)>4e_0-D_0\). Indeed \(L+I=D_0-2C>e_0\), and for \(C\le e_0/2\) one even has \(L>e_0\), while otherwise \(2L>e_0\). Thus \(2m_0+g>D_0\), \(3m_0>D_0\) and \(m_0+L>D_0/2\). These prove the comparison of the polar functions and insensitivity to the indicated chart change. For the low scalar line \(h\le 2e_0\), the second and fourth minima \(D_0-C,2(D_0-A)\) exceed \(h\), as does \(3(D_0-A)/2+A\). The three coefficient changes in \(P(-z)\), after dividing by \(P(-z)\) and removing height \(h\), have margins at least \(4D_0-2C-4h,\ \min(4D_0-2I-4C,3D_0-C)-3h,\ 2D_0-2C-2h\), all strictly positive. For the high line \(h\ge2D_0-2e_0\) the midpoint correction above applies since \(h>4e_0\). The selected depth \((h-I-2C)/2\) exceeds \((D_0-A)/2\) by at least \((D_0-2e_0-C)/2>0\). The coefficient bounds give \(vX_z>h/2\) using \(h-D_0>C\) and \(3h/2>2I+4C\). The term \(N_R\delta_R/z\) has order \(h-2I-4C>-e_0\) by \(h\ge2D_0-2e_0\) for \(2C>e_0\), and by \(h>4e_0\) otherwise. Thus the completed-square phase squares to one. Since \(D_0\) is an odd quarter, the two ground lines with those low and high integral heights and the relative field cover all four valuation classes on the stated ideal. For \eqref{calc:207a} this proves the untwisted statement with an auxiliary real \(e_0\). In \eqref{calc:201e}, \eqref{calc:201f} with \(q\ne0\) one still needs \(2P+g>M\), equivalently \(g>4B-M\). When \(D_0>3B\) take \(e_0\ge B\). In Proposition~\ref{calcs:D4.28} use \(g\ge\min(C+I,2C)>B\) and \(M\ge3B\) instead. Thus replacing the bound on 2 does not silently replace the test break.
\end{proof}

\section{Tests beyond the last permutation break}\label{sec:group-D4.22}\runningguide{Part \thepart\quad\S\thesection\qquad Tests beyond the last permutation break}

Above the last permutation break we compare the norm terms that
survive in the ground additive character. The fourth coefficients
are needed when the relative gain is small.

\subsection{The last permutation break and the common norm}

\begin{proposition}[Tests beyond the last permutation break]\label{calcs:D4.22}
In the induced scale of \eqref{calc:189f}, let \(I=i/2\),
\(C=l/4\), \(B=j/2\), and \(D_0=s/4\), with \(l\)
the least arithmetic relative break. If
\[
 D_0>3e,\qquad B>C+I/2,
\]
the signed comparison holds with every scalar translate,
for either order of \(I\) and \(C\).
\end{proposition}
\begin{proof}
Put \(A=I+C\) and \(F_*=C+I/2\). By Proposition~\ref{calcs:D4.16}
we need only consider \(3C+I\le D_0<4C+I\).
In particular \(C<e,\ l\) is odd. Here
\(D_0>3F_*>2A\). If \(D_0\le4C\) then \(I<C\).
Keep the notation \(P=M-2B,\ z=\beta+q,\ Q=z^2+pz+n,\ V=\alpha z/Q,\ T=M-t,\ P_0=B-F_*,\ L_D=B-A/2\)
of Proposition~\ref{calcs:D4.15}, also allowing \(q=0\).
To separate the two uses of \(d\), write
\(d=c+q,\ d_0=4B-M-A\). In particular
\begin{equation*}
\fitmath{.987\linewidth}{P>B>F_*>\max(C,I),\quad
      M+B>4F_*,\quad M+P>4F_*,\quad d_0<P_0 .}
\end{equation*}
All expressions with \(q\) in an exponent disappear if the
scalar is absent. Set \(Y=N_{D/R}\beta,\ Z=N_{D/R}z,\ Q_R=Z+n\), and write
\(J=\Tr_{R/F}(\delta_R/Q_R).\)
Here \(vJ\ge2M-2C\). We first compute the joint integral
at the arithmetic coefficient. The additional factor relative
to the calculation of \eqref{calc:181b} or the second calculation of
\eqref{calc:182d}, with \(Q_\nu(V)\) kept in either, is
\begin{equation}\label{calc:202b}
\fitmath{.86\linewidth}{{\psi_F\big(q\{\alpha J+(q^2+n)J^2\}\big).
       }}
\end{equation}
The second summand in braces will account for an actual
quadratic norm in the displacement.

\proofstep{1}{Averaging with source and test corrections}\hypertarget{proofstep:4911146}{} 

The trace gains are \eqref{calc:155c}. The two outer steps of \eqref{calc:181b}
and \eqref{calc:182d}, through constancy on the indicated classes,
use just \(M>3B,\ B>F_*,\ A<2B\) and the gains \(A,I\)
on odd and second coefficients. In particular the source refinement on the required ideals is obtained by
the polar calculation of Proposition~\ref{calcs:D3.38}, since \(3P>M\).
For \(d_0\ge0\) keep both cubic expressions as there.
For \(d_0<0\) the quotient is \(Q_\nu(N_{E/D}y)\).
These assertions concern the integrands, prior to applying
a scalar presentation. They hold also if \(M>4B\),
where \(P>M/2\) makes this last quotient one. In that
case the first localization uses \(Y_0=(M-A)/2\);
the source trace on \(v y\ge X=P/2\) has order
\(\ge Y_0\), the test trace has order
\(\ge X+A/2\), and \(3(X+A/2)>t-B\).
The fourth terms are killed by \(4X>M\).

If \(q=0\), the average with \(d_0\ge0\) needs only
the precision \(d_0<P_0\), and for \(d_0<0\) the
quotient is one. If \(P>2C\), the usual precision
\(\max(0,d_0,(4B-M-I)/2)<P_0\) works, and both
terms of \eqref{calc:202b} are trivial by \(M>2C+2B>4C\).
For $q\ne0$, $P\le2C$, apply the common average in
Lemma~\ref{calcs:D4.23} below with $X=P/2$ and $T=M-t$.
It retains the additional representative $a_0$ and gives both
terms of \eqref{calc:202b}. The hypotheses above
ensure $M>3B$, $B>F_*$ and the trace and minor estimates used
there.

\proofstep{2}{The scalar presentation and the test arguments}\hypertarget{proofstep:4912615}{} 

First take \(D_0\le4C\). We use the displaced presentation
\eqref{calc:191h}, with \(C\) for its relative trace gain, as in
Proposition~\ref{calcs:D4.18}. The calculation of \eqref{calc:191d} at \(d\)
requires the square approximation to gain \(C\) after
tracing. Take the square approximation in \(E/RH\).
Its gain \(C/2\) together with \(L_D>C/2\) suffices.
The two source supplements \(D(d)\) of \eqref{calc:191h} are
one. Indeed the norm uses \(M+B>4F_*\), and the
traced cubic uses
\(M+2L_D>4C+I\) by \(M+2B>5C+2I\).
The scalar and list arguments of Corollary~\ref{calcs:D4.17} preceding the
joint integral are independent of \(B\).
In particular they include \(S=3l\) by Proposition~\ref{calcs:D4.18}.

We describe explicitly the use of the two different quartic
polynomials in the test comparison. Keep the references
of \eqref{calc:170a}, in particular the actual square at \(q\)
when the scalar dominates. We apply the compact differential
in the compact quartic first. For \(3j\le b<4j\) and
\(d_0<0\), the first line of \eqref{calc:154b} holds by
\(M+\min(A,B)>4B\). Retain the actual single-unit factor
\(Q_{\Gamma_*}(V_*)\), equal to \(Q_\nu(V)\) by \eqref{calc:201f}.
For \(d_0\ge0\) the differential of \eqref{calc:180a}--\eqref{calc:181c}
uses this same factor and \(\psi_F(\alpha^2 J_{\rm cub})\)
of \eqref{calc:181b}, with \(J_{\rm cub}=\Tr_D(z^3/(z^2+n)^2)\).
The latter can be evaluated on either quartic, since
the companion change gains \(m_0=D_0-2C\) and
\(M-4B+m_0>0\). In these comparisons the odd and second
coefficient bounds on the compact side are at least \(A,I\).
All quantities in the test differentiation, including
its scalar arguments, are computed first with that same
compact source. For \(b>4j\) use the common quadratic
coefficient, and \(P>M/2\) kills the differential.

In passing from the compact-source polynomial to the
arithmetic one the formal test quotient at the inverse
coefficient is unchanged. Indeed
\(v((x_*-x_P)/c)\ge m=M-2C\), where \(x_*\) here
denotes the inverse coefficient for the compact polynomial.
This follows by integral reduction of the scaled basis,
using \eqref{calc:191f} and its coefficient bounds at \(d\).
On a common test ideal the formal change has phase
\(\psi_F(-(x_*-x_P)N_H y)\). For \(d_0\ge0\)
use \(2v y\ge P+A\) as in Proposition~\ref{calcs:D3.38}, with
\(m+P+A>t\). For \(d_0<0,\ b<4j\), use
\(v y\ge B\) as in \eqref{calc:155a}, with \(m+2B>t\).
If \(A\ge B\), \eqref{calc:170b} already makes the quotient one.
For \(t>4B\) take \(2v y\ge t-2B\) in \eqref{calc:120b}:
the trace is ordinary, \(3(t-2B)/2>t-B\), and both
scalar norm terms are ordinary since their heights are
below \(t\). Translation above \(t/2\) selects this
ideal by trace duality. Here \(m>2B\). These checks
allow the formal identity of \eqref{calc:108f}--\eqref{calc:109i} at the
arithmetic source with the original test offset.
In particular no actual comparison at a displaced
nonground scalar is needed.

\proofstep{3}{Matching the squares with the displacement}\hypertarget{proofstep:4915631}{} 

For clarity write \(p_R=\Tr_{D/R}\beta\),
\(n_R=N_{D/R}\beta\). The displacement is exactly
\begin{equation*}
\fitmath{.987\linewidth}{\mathcal X_d=d\Tr_{RH/H}
           \frac{\delta_R}{n_R+p_R d+d^2}
                 +\frac{d^2 N_R\delta_R}{P_\beta(-d)} .}
\end{equation*}
We have
\begin{equation}\label{calc:202c}
\fitmath{.86\linewidth}{\mathcal X_d\equiv d J
                           \pmod{v>\max(2B,M/2)} .}
\end{equation}
The last term has order at least \(2M-4C-2I>2B,M/2\)
since \(M>3B,\ B>F_*\). In the first denominator the
change to \(Q_R\) has relative order at least \(C\)
by \(d^2=q^2-n+(2q+p)c\), up to the sign of \(n\).
The gain \(I\) in the outer trace holds termwise
on products from \(R,H\), giving error of order
\(\ge M-C>2B,M/2\).
The change of the constant coefficient \(G\ell\),
divided by its old value, is \(qJ\) through order
\(2B\): the part from \(c\) gains \(B\) and the
inverse part of the old unit gains at least
\(\min(A,B)\). Here \(M-2C+\min(A,B)>2B\).
Consequently the quadratic character gives
\(\psi_F(\alpha q J)\).

In the cancellation of \eqref{calc:170e}, \(\xi\) is ordinary at
\(\mathcal X_d\) by \(M+B>4C\). The scalar at the
trace is ordinary too. The norm has order at least
\(2m>M/2\), and its product with the trace is killed
by \(3m>M\). Thus exactly the remaining factor
\(\psi_F(-qN_H\mathcal X_d)\) of \eqref{calc:191k} is needed,
together with the quadratic character just computed.
The two scalar endpoints at \(q\) cancel their
own displacements by \eqref{calc:191g} and its factor
\(Q_\chi(\mathcal X_q)\). By \eqref{calc:202c}
\begin{equation*}
\fitmath{.987\linewidth}{qN_H\mathcal X_d\equiv q(q^2+n)J^2
                                           \pmod{v>0}.}
\end{equation*}
For the polar error use \(m+B>M/2\), and
\(v(qp)\ge-2M+B\) in \(n_d\), with \(M+B>4C\).
Both remaining phases have exponent two since
\(2B-m<e,\ M+e>4C\). They give precisely \eqref{calc:202b}.
This proves the comparison for \(D_0\le4C\).

\proofstep{4}{Source correction for \(D_0>4C\)}\hypertarget{proofstep:4917704}{} Assume \(D_0>4C\). 

Here Proposition~\ref{calc:131} is available at the true arithmetic coefficient.
Indeed \(D_0>2A\), and by Proposition~\ref{calcs:D3.50} one may first scale
by a totally ramified tame cubic to ensure
\(D_0>\max(4C,\lceil2A\rceil)\). We use Proposition~\ref{calcs:D3.6} to assume
\(M\le4B,\ 3B\le t<4B\). The two supplements at the
test are one by Proposition~\ref{calcs:D4.16}, using
\(M+B>4F_*,\ D_0+A-f>4C+I\) for \(f=\max(4C,\lceil2A\rceil)/4\).
For the latter inequality if \(f>C\), use
\(D_0>4f,\ f>C\). The last square term of \eqref{calc:202b}
is killed by \(M>4C\).
It remains to identify the source character in the
comparison of \eqref{calc:181b} and \eqref{calc:182d}. We claim
\begin{equation}\label{calc:202d}
\fitmath{.86\linewidth}{\mu(1+V)=\psi_F(\alpha qJ).}
\end{equation}
When \(P>2C\) both sides are one by \eqref{calc:182f}.
Otherwise the odd increments have order
\(\ge P+M-D_0\), using \(\alpha\beta/Q_R\) when
\(q\ne0\). The odd argument of Proposition~\ref{calcs:D4.16} still works:
the perturbation has margin \(\ge P-C>0\), the
norm margin is at least \(M+P-4F_*>0\), and the
cubic is killed by \(P>I\). Indeed the latter
cutoff in \eqref{calc:182f} is \(w-K\le 2i\) in quartic grades.
Replacing \(Q\) by \(Q_R\) and separating the odd
part uses \(P+C,P+B,2P>2C\). To see the reduction
explicitly, expand \(\alpha/Q_R=t_1+t_2/Y\) in the
valuation basis of \(R\); the odd part is
\(t_1\beta-t_2/\beta\) modulo orders \(>2C\)
by the relative trace gain \(C\). Thus only
\(x=\alpha q/Q_R\in R\) needs comparison.

Although the absolute coefficient is common in Proposition~\ref{calcs:D2.10},
the relative coefficient in \eqref{calc:149b} has moved. Write
\(x=a+bY\) with orders of both terms at least \(P\).
We use \(1+a-b\beta^2\) instead of \(1+x\) in \(\mu\)
by \(P+C>2C\). The label on the compact side there
is the value at \(1+a-b\gamma^2\) of the genuine
compact label. In fact the coefficient changes of
\eqref{calc:161c} have excesses at least \(D_0-2C\),
\(\min(2D_0-4C-2I,D_0-C)\), and \(D_0-2C\).
All exceed \(D_0/2\), by \(D_0>4C,\ D_0>3F_*\).
Thus \eqref{calc:116b} gives this power-basis transport on units,
with the identification by compact separation of \eqref{calc:137c}.

In both fields return to \(1+x\). The arguments differ
by orders \(\ge P+C>D_0/2\), since \(D_0<4C+I\).
Their ordinary exponents differ up to sign by
\begin{equation*}
\fitmath{.987\linewidth}{\frac b{1+x}\big((p_R+\delta_R)^3-p_R^3-2Y\delta_R\big)}
\end{equation*}
over \(R\). The first difference has order at least
\(P-I\) after the multiplier and the last term at least
\(P+e-2C-I\), both killed after tracing. This follows by
\(v b\ge P+2D_0,\ v p_R\ge-D_0+C,\ D_0>3C+I\).
At \(1+x\) the ratio is the relative determinant
character \(\omega_{D/R}(1+x)\) by \eqref{calc:130i}, or \eqref{calc:136a}
if \(I>C\), since \(P>I\). This equals
\(\psi_R(\delta_R x)=\psi_F(\alpha qJ)\) by \(P>C\).
This proves \eqref{calc:202d}. Hence the joint average \eqref{calc:202b}
gives the needed compact factor also in this range.
The comparison follows by signed descent as in \eqref{calc:189f}.
\end{proof}

\begin{lemma}[The common scalar norm average]\label{calcs:D4.23}
For \(B>C+I/2\), under the trace, minor, and actual-to-formal
quotient hypotheses of Proposition~\ref{calcs:D4.15} and \eqref{calc:202b},
the scalar norm average contributes exactly the factor
\eqref{calc:202b}. Neither \(P>2C\) nor \(2P_0>D_1\)
is required. The signed identities of \eqref{calc:202c}
follow subject to \eqref{calc:191g}, \eqref{calc:191k},
and the source unit and polynomial transport. With the scalar
transport of \eqref{calc:208a}, this calculation requires no
additional assumption \(D_0>3e\).
\end{lemma}
\begin{proof}
Put \(F_*=C+I/2\) and write
\[
 A=I+C,\quad P=M-2B,\quad X=P/2,\quad P_0=B-F_*,
 \quad L_D=B-A/2=P_0+C/2.
\]
We use the trace and minor estimates of \eqref{calc:155c}
and the actual to formal quotient of \eqref{calc:180c}
or, for $d_0<0$, \eqref{calc:182d}.
For $q=0$ there are no scalar norm changes. At $M=3B$
the argument of \eqref{calc:193c} uses only
$A<3B/2$, $M-A+I/2>M-B$ and $P_0>d_0=B-A$.
For a dominating scalar $M>3B$, $P>B$. If $P>2C$,
$\max(0,d_0,(4B-M-I)/2)<P_0$ and both terms are trivial
since $M>2C+2B>4C$. Otherwise put

\begin{equation*}
\fitmath{.987\linewidth}{R_0=2C-P,\quad D_1=P_0+R_0/2,\quad d_0=4B-M-A .}
\end{equation*}
One has \(0\le R_0<\min(C,2C-I,B-I)\), since \(P>B>C+I/2>\max(C,I)\) and \(P+B>2C+I\). Also \(d_0<P_0\) and \(D_1<\min(B,L_D)\).

\proofstep{1}{Three representatives of the stationary centre}\hypertarget{proofstep:4922265}{}  Average on
$2v y'\ge M-A-D_1$. Changes of order $>X+D_1/2$ leave the
quotient fixed by $2P+2D_1+I=M$, $D_1>d_0$ and $L_D>D_1$.
The test trace norm has margin $C-I/2-R_0/2+M-t>0$.
For $S=\Tr_{E/D}y'$ we have $2v S\ge M-A+2L_D-D_1>M-A$.
The untwisted source and the scalar on the ground trace are
ordinary. In the inverse refinement $\psi_F(q E_2(S))$ the
norm of the relative trace vanishes in the phase since
$2P_0+2C-I>D_1$. Represent the remaining
$\psi_R(q N_{D/R}S)$ by $a_0$ using \eqref{calc:130b}.
After normalizing the raw character of \(R\), the coefficient
has intrinsic height \(2(M-I)\), so the required domain is
\(2v S>M-I-C\), as just checked. Since
\(\psi_D(a_0 S)=\psi_E(a_0 y')\), this adds \(a_0\) to
the centre numerator. With $L,L_c$ as in \eqref{calc:198c} we get
\[
 v a_0=v L+P_0,\qquad N_{D/R}a_0=-\delta_R q(1+O(C)),
 \qquad y_{\rm cen}=(L+L_c+a_0)/(z+c),
\]
where the error has order at least $C$. The gains for $L_c,a_0$
over $L$ are $(P_0+M-t)/2,P_0$. Their polar errors vanish
by $L_D>D_1$ and $M\ge t$, so \eqref{calc:198d}
still applies.

Choose \(R_0<2\eta<\min(C,2C-I,B-I)\). On \(v x>B-I/2-\eta\), the first norm trace and the traced second term are ordinary for the ground quadratic character. Its other second term is killed by \(2C-I>2\eta\); the third and fourth are killed by \(2\eta<B-I\) and \(A=I+C\). This gives \(a_D=\alpha+a_1\) through relative precision \(P_0+\eta>D_1\). On \(v x>C-\eta\) the trace is ordinary since $B-I/2>\eta$. In \eqref{calc:198f} take $a_J$ to be $\delta_R$ plus the representative of $\psi_R(\delta_R N_{RH/R}x)$ through relative order $\eta$. The mixed term after norming the two linearizers down gains \(B-I/2+P_0>R_0\) relatively. The error in their sum has gain \(\eta\), becoming at least \(\min(2\eta,\eta+B-I/2)>R_0\) under norm. Thus in all cases
\(N_{J/R}a_J\equiv_{R_0}-\delta_R\alpha+\delta_R^2,\qquad J=RH .\)
The relative order of the square is \(2P_0\); it disappears exactly at the precision needed in Proposition~\ref{calcs:D4.16} since \(2P_0-R_0=M-4C-I>0\) there. No such deletion is made in \eqref{calc:202b}.

\proofstep{2}{Evaluating the three norm corrections}\hypertarget{proofstep:4924157}{}  Write \(u_1,u_2\) as in \eqref{calc:198g} and \(u_3=a_0^2/Q\).
In the norm of the selected centre the three changes to \(V\)
are \(u_1,u_2,u_3\) through order \(P+D_1\), up to signs,
since the cross traces gain \(L_D>D_1\). Their orders are
at least \(P+P_0,P+P_0+M-t,P+2P_0\), respectively.
The offset and polar comparisons use
\(2P+P_0+A-M=P_0-d_0>0\), and the cubic comparisons use
\((P_0+M-t)/2>d_0/2\) if \(d_0\ge0\). Thus the change
in \(Q_\nu\) is the phase of \(q\sum_i N_{D/R}u_i\) over \(R\),
as after \eqref{calc:198g}. Indeed the norms of the relative traces
are killed by \(2C-I>R_0\), since \(2(P+P_0)+I=M-R_0\).

Modulo errors of order \(>2(P+P_0)+R_0\), the three norms are
\[
 \frac{-\delta_R\alpha Z}{Q_R^2},\qquad
 \frac{(-\delta_R\alpha+\delta_R^2)n}{Q_R^2},\qquad
 \frac{\delta_R^2 q^2}{Q_R^2}.
\]
For the second, use transitivity as in \eqref{calc:198g}.
The error \(C/2\) for \(L_c\) gains to at least \(C\)
under \(J/R\). For the third, square \(N_{D/R}a_0\).
The replacement \(Q\mapsto Q_R\) gains at least \(C>R_0\).
Consequently the surviving exponent over \(R\), with signs
invisible at deficit \(R_0<e\), is
\begin{equation*}
\fitmath{.987\linewidth}{\frac{q}{Q_R^2}\left[\delta_R\alpha(Z+n)+\delta_R^2(n+q^2)\right].}
\end{equation*}
Passing to the square of the trace costs \(M-4C-2I+e>0\) by \(M>3B,\ e\ge B,\ B>F_*\). This yields \eqref{calc:202b}. In Proposition~\ref{calcs:D4.16} the square has positive margin \(M-4C\), leaving exactly \eqref{calc:198b}.

For the comparison with the polynomial displacement, \(2M-4C-2I>2B,M/2\) and \(M-C>2B,M/2\) follow already from \(M\ge3B,\ B>F_*\). In the first denominator of \eqref{calc:202c} use products of elements of \(R\) and \(H\) in the geometric expansion, so that tracing the \(R\)-factor retains the full gain \(I\). With \(m=M-2C\), the norm cross term has margin \(m+B-M/2>0\), and the replacement of \(N_H(q+c)\) by \(q^2+n\) costs \(M+B-4C>0\). This verifies both signs modulo the raw conductors in \eqref{calc:202c}, conditional on \eqref{calc:191g}, \eqref{calc:191k} and on the source unit and polynomial transport. Where \eqref{calc:208a} uses its own scalar transport, this calculation applies to that transport without importing the assumption \(D_0>3e\) of Proposition~\ref{calcs:D4.22}.
\end{proof}

\begin{proposition}[The test break at the last source break]\label{calcs:D4.24}
For a strict pair in the induced scale of \eqref{calc:189f},
put \(I=i/2\), \(C=l/4\), and \(B=j/2\), with \(l\)
the least arithmetic relative break. If
\[
 D_0=s/4>3e,\qquad B=C+I/2,
\]
then the signed test agrees on the entire scalar orbit.
Every \(I<2C\) is allowed.
\end{proposition}
\begin{proof}
Put \(A=I+C\). Since \(D_0>3B>3C+I\), the relative
arithmetic and compact breaks agree by
\eqref{calc:134b}, \eqref{calc:140b}, also after scalar moves. By Proposition~\ref{calcs:D4.16} take
\(D_0<4C+I\). Keep \(D/R/F,\ H/F,\ E=DH,\ J=RH\),
allowing the product algebra. Write \(z=\beta+q,\ d=c+q,\)
\(z_E=z+c,\ M=\max(D_0,t,h),\ p=\Tr_H c,\)
\(n=N_H c,\ Q=z^2+pz+n,\ V=\alpha z/Q\), using
\(\alpha,\delta_R\) for the two ordinary coefficients of
\eqref{calc:198b}. As usual \(q=0\) or \(h=M>\max(D_0,t)\).
Write \(Y_0=N_{D/R}\beta\) and \(Q_R=Y_0+q^2+n\).
It has order \(-2M\) by the unique largest depth.

The gains of \(D/R,J/R\) are both \(C\), that of \(J/H\)
is \(I/2\), and those of \(E/D,E/J\) are both \(\ell\),
where \(0\le2\ell\le C\) by \eqref{calc:148b}. Put
\begin{equation*}
\fitmath{.987\linewidth}{\begin{gathered}
  W=A+\ell,\quad \Gamma=\min(I/2,2\ell),\quad
  X=M/2-B,\quad Y=(M-W)/2,\quad P=2X,\\
  p'=C-2\ell,\qquad \rho=4C+I-M<B-I=C-I/2,\qquad
  T_i=e_{i,E/H},\quad E_2=e_{2,D/F}.
 \end{gathered}}
\end{equation*}
In particular \(I+\rho<B\) and \(Y>X\).

\proofstep{1}{The four norm terms}\hypertarget{proofstep:4927784}{} 

We use the centre \(x_*=L/z_E\) from \eqref{calc:127b} on \(v y>Y\).
The summands in \(L\) come from the four norm phases below.
\begin{equation*}
\fitmath{.987\linewidth}{\psi_F(q N_H T_1(y)),\quad
 \psi_D(\beta N_{E/D} y),\quad
 \psi_J(d N_{E/J} y),\quad
 \psi_H(d N_{J/H}\Tr_{E/J}y).}
\end{equation*}
This is the decomposition of \(T_2\) in \eqref{calc:127a}.
Denote their representatives by \(L_q,L_\beta,L_d,L_J\),
and their quotients by \(z_E\) by \(x_q,x_\beta,x_d,x_J\).
They have respective lower bounds
\begin{equation}\label{calc:203b}
\fitmath{.86\linewidth}{v x_q\ge X,\qquad v x_\beta,v x_d\ge X+p'/2,\qquad
                   v x_J\ge X+(B-I)/2 .}
\end{equation}
Indeed use \eqref{calc:130b} on each norm. For the two middle ones
the required lower bound on twice the argument order is
at most \(M-A-\ell=M-B-I/2-\ell=2Y\).
At \(\ell=0\) both phases are trivial on this ideal and we
take zero representatives. For the two outside ones use
\(2vT_1(y)>M+W-2B>M-B\) and
\(2v\Tr_{E/J}y>M-A+\ell\ge M-B-I/2\).
The raw orders of \(L_q\in H\) and \(L_J\in J\) are
at least \(-M/2-B\) and \(-(M+B+I)/2\).
Those of the two middle representatives are at least
\(-(M+A)/2-\ell\).

We obtain exactly the quotient
\begin{equation}\label{calc:203c}
\fitmath{.86\linewidth}{K_E/G_E=\psi_F(-q N_H T_2(x_*)) .}
\end{equation}
Here and in the following formulas at \(q=0\) the displayed
scalar phase is one. To check \eqref{calc:203c}, use the two stationary
sets of \eqref{calc:191k} with \eqref{calc:126c}. At the centre the test trace
is ordinary by \eqref{calc:148d}. The test minor has order at least
\(2X+I/2>(M-B)/2\). For the two middle terms use
\(p'+\Gamma\ge I/2\), and the polar gain is \(W-B\ge I/2\).
For \(x_q\) use the product gain \(I\). For \(x_J\) use
the gain \(I/2\) on \(a/z_E,\ a\in J\), from \eqref{calc:127a}. Indeed
the relative trace to \(J\) gains \(C\) termwise on the
geometric expansion from \(D,H\), and \(2C>I/2\).
On \(v y\ge Y\) we have \(2Y+\Gamma>M/2\) by
\(M>3B\) and \(I<2C\). The source trace reaches \eqref{calc:122c}
since \(X\ge(D_0-A-C)/2\) and \(4X>D_0-A\).
Its norm is ordinary by \(2X>(M-A)/2\).
The ground second minor is ordinary by
\(2X+I=M-2C\) when \(M>4C\), and otherwise by
\(vT_2\ge2X+I/2\) with the trace gain \(B\) and
\(v N_H T_1>M-B\). In both cases the trace to \(F\)
is ordinary since \(X+W>M/2\).

All higher estimates in \eqref{calc:126c} follow from
\(M>3B,\ W\ge A>B,\ 4X+B>M\). For clarity the
trace-times-minor and third terms are kept together by
Newton's identity. The denominator errors use
\(4X+2W-A>M,\ 4X+2W-B>M,\ 5X+W>M\), and the
sixth coefficient uses \(6X>M\). On \(Y\) the
cubic is killed by \(3Y+W>M\).
At the centre its nominal margin is
\(3X+W-M=\ell-\rho/2\).
Every term with \(x_\beta,x_d\) or \(x_J\) gains
at least \(\min(p',B-I)/2\), sufficient since
\(2\ell+p'=C>\rho,\ B-I>\rho\).
The term in \(x_q\) alone has trace gain \(A+B\)
on products and \(3X+A+B>M\). The fourth test norm
is killed already at \(X\). This proves \eqref{calc:203c} by the
two translations of \eqref{calc:148a}.

\proofstep{2}{The character of the third quadratic extension of \(R\)}\hypertarget{proofstep:4930919}{} 

Only \(q\ne0\) needs the next calculation. The precise answer is
\begin{equation}\label{calc:203d}
\fitmath{.86\linewidth}{N_H T_2(x_*)\equiv E_2(V)
     +\Tr_{R/F}\left(
          \frac{\alpha\delta_R}{Q_R}
           +\frac{\delta_R^2(q^2+n)}{Q_R^2}\right)
                         \pmod{v>M}.}
\end{equation}
All terms are killed if \(\rho<0\), using
\(4X+I=M-\rho\). Assume \(\rho\ge0\).
Let \(a_D,a_J\) be the raw ordinary coefficients of
\(E/D,E/J\), taken to be zero for \(\ell=0\), and put
\(\delta=\alpha+\delta_R\). We claim that through
order \(-4B+\rho\)
\begin{equation}\label{calc:203e}
\fitmath{.86\linewidth}{N_{D/R}a_D\equiv\alpha\delta,\qquad
       N_{J/R}a_J\equiv\delta_R\delta.}
\end{equation}
On either \(K=D,J\), the character of \(E/K\) equals
the pullback by \(N_{K/R}\) of the product of the
characters of \(D/R,J/R\). Indeed the factor belonging
to \(K/R\) pulls back trivially. This product is ordinary
with coefficient \(\delta\) on \(R\)-orders \(>B\),
using the ordinary law of \(\kappa\) and the killed norm
term for \(\kappa\circ N_R\). Choose
\(\rho<2\eta<B-I\) and test on \(v y>C-\eta\)
in \(K\). This is in the ordinary range of \(E/K\)
since \(C-\eta>\ell\). The relative trace and norm
both have order \(>B\) since \(2C-2\eta>B\).
Hence \(a_K\) agrees modulo orders \(\ge-2B+\eta\)
with \(\delta\) plus the representative of
\(\psi_R(\delta N_{K/R} y)\) from \eqref{calc:130b}.
This representative has order at least \(-2B\),
its domain contains the given ideal by \(2\eta<C\),
and its norm is \(-\delta\) times the ordinary coefficient
of \(K/R\) to precision \(C\). For \(J/R\) this latter
coefficient agrees with \(\alpha\) to relative precision
\(B-I>\rho\), by testing on \(v y>B\) in \(R\).
The mixed trace gains \(C>\rho\), and
\(2\eta>\rho\) suffices for the pure error.
The two norms therefore give
\(\delta^2-\delta\delta_R,\delta^2-\delta\alpha\),
respectively, proving \eqref{calc:203e}, including split cases.

In \eqref{calc:203c} we may first separate the three contributions of
\(x_q,x_\beta,x_d\). Indeed each polar involving a middle
term gains at least \(W-B+p'/2=(C+I)/2>B/2\) over \(2X\),
and a polar with \(x_J\) gains at least \(B/2\) as well.
The pure minor of \(x_J\) gains \(B-I+I/2>B/2\).
Since \(I+\rho<B\) and the outer mixed trace gains \(B\),
all these errors vanish through order \(M=4X+I+\rho\).
Each remaining norm of a minor is its square and hence
the minor of the square at this precision, as \(e\ge B\).

By \eqref{calc:130b}--\eqref{calc:130c}, in those three squared arguments replace
\(L_q^2,L_\beta^2,L_d^2\) by
\(\alpha q,a_D\beta,a_J d\), respectively.
For the first the precision is \(B\); for the others
it is \(\ell\) relative to the bounds \eqref{calc:203b}.
This suffices since
\(2p'+\min(\Gamma+2\ell,W-B+\ell)\ge B>I+\rho .\)
The zero choices at \(\ell=0\) need no substitution.
Also \(z_E^2\) agrees with \(Q\) to relative precision
\(B\), and \(Q\) with \(Q_R\) to precision \(C\).
The latter suffices by the polar gain \(W-B\ge I/2\)
and \(C+I/2=B\).

For the two arguments in \(D\) use the trace of
\(N_{D/R}\) in the minor, since the other term gains
\(2C>B\). For \(a_Jd/Q_R\in J\), the minor is
\(\Tr_{J/H}(a_J^2d^2/Q_R^2)\) at this
precision, since \(E/J\) repeats the two embeddings.
Replace \(a_J^2\) by \(N_{J/R}a_J\) to relative order
\(C\) before the trace of gain \(I/2\), and \(d^2\) by
\(q^2+n\) to order \(B\). We obtain the trace from \(R\) of
\begin{equation*}
\fitmath{.987\linewidth}{\frac{\alpha^2 q^2+\alpha\delta Y_0+
                              \delta_R\delta(q^2+n)}{Q_R^2}}
\end{equation*}
by \eqref{calc:203e}. In this precision \(E_2(V)\) is the trace of
\(\alpha^2(Y_0+q^2)/Q_R^2\). Expanding
\(\delta=\alpha+\delta_R\) now proves \eqref{calc:203d}.

\proofstep{3}{Matching the compact source correction}\hypertarget{proofstep:4934790}{} 

If \(D_0>4C\) use Proposition~\ref{calc:131} at the common absolute coefficient,
after an odd tame enlargement if needed to obtain
\(K=\max(4C,\lceil2A\rceil)<D_0\), since \(D_0>3B>2A\).
Both source supplements are one by \(M+B>4B\) and
\(D_0+A-f>4C+I\) when \(I<C\).
For \(I>C\), take \(f=\lceil2A\rceil/4\) after sufficient
tame scaling, since \(D_0+A/2>3B+A/2>4C+I\).
The test quotient is ordinary as in \eqref{calc:182d} since
\(A>B,\ M>3B\). The kernel on the odd part of \(V\)
and \eqref{calc:198b} on its even part hold as in \eqref{calc:202d}.
If \(I>C\), use \eqref{calc:136a} on the compact \(R\)-units,
since \(P>B>I\). The power-basis transport still applies since
\(2D_0-4C-2I>D_0/2\) by \(D_0>3B\), and
\(P+C>D_0/2\) by \(D_0<4C+I\).
On \(V\) the untwisted refinement is one by \(2P+A>M\)
and the scalar contributes the minor \(E_2(V)\).
The last summand of \eqref{calc:203d} vanishes since \(M>4C\) and
\(M+e>4B\), by the trace-square identity in Proposition~\ref{calcs:D4.22}.
Thus \eqref{calc:198b} and the scalar minor give exactly \eqref{calc:203c},
with both absent when \(q=0\).

If \(D_0\le4C\), necessarily \(I<C\). We use \eqref{calc:191h} with
\(C\) in place of \(e\) on the source as in Proposition~\ref{calcs:D4.18}.
For its cubic trace calculation choose \(r_d\in J\)
by \eqref{calc:127d}. Its square precision \(I/2\) is sufficient
in \eqref{calc:191d} because the trace of an element of \(J\) to
\(D\) gains \(C\). First replace \(z_E^2\) by
\(-Y_0+d^2\) to relative precision \(C\).
This also gives \(v S'\ge M/2+C\), so the cubic
supplement is one by \(M>3B\). The norm supplement
is one since \(M+B>4B\).
We use the compact differential and the reducible reference
as in \eqref{calc:199d}, retaining the scalar second minor by \eqref{calc:201e}.
The compact unit is ordinary before the scalar since
\(2P+A>M\). At a dominant scalar the test and scalar
trace refinements of the displacement are one since
\(m=M-2C\) satisfies \(2m>M-B\) and \(m+B>M/2\).
This also handles the test alone when \(q=0\).
As in the last paragraph of \eqref{calc:199d}, retain the middle
coefficient of the relative quadratic. Through order \(2B\)
the displacement is
\(d\Tr_R(\delta_R/Q_R)\), since the
relative precision required is \(\rho<B-I<C\),
and the quadratic displacement has order
\(\ge\min(2M-4C-2I,M-C)>2B\).
Its constant projection therefore gives the middle
term of \eqref{calc:203d} against \(q\), with zero contribution
when \(q=0\), and its norm gives the last term
by the trace-square identity since \(I+\rho<e\).
The calculation holds also at the zero test input.
Thus both ratios, divided by that input for a dominant
scalar, agree by \eqref{calc:203c}--\eqref{calc:203d}.
\end{proof}

\subsection{Relative gains and fourth coefficients}

\begin{proposition}[Smaller relative gains above \(12e\)]\label{calcs:D4.25}
Let \(l=4f\) be the least arithmetic relative break,
with the convention of Proposition~\ref{calcs:D4.20}, and let \(i=2I\).
If \(f<I\) and \(s>12e\) is odd, then every signed test
agrees on the scalar orbit.
\end{proposition}
\begin{proof}
Since \(D_0=s/4>3e\), it suffices to take \(I<e\) by
\eqref{calc:197a} and \(B<f+I/2\) by Propositions~\ref{calcs:D4.22}
and~\ref{calcs:D4.24}.
As in Proposition~\ref{calcs:D4.20} we may restrict to \(D_0<4f+I,\ D_0\le2e+2f\)
by Proposition~\ref{calcs:D4.16} and \eqref{calc:190a}, since either larger depth forces
\(V>0\). Thus \(f>e/2,\ 0\le V<f,\ A=I+f>e\);
\(l<4e\) is odd. In \eqref{calc:200b} replace the allowance \(U\) by
\(L=\max(0,u+e-I)\). We have
\begin{equation*}
\fitmath{.987\linewidth}{2f-I>u+3(e-I),\quad 3u+3(e-I)<I,\qquad
 2L<f,\quad 2f-I>L,\quad I-V>2L .}
\end{equation*}
These follow from \(D_0=I+3f+V>3e,\ u+V=I-f\),
using \(f>u+2(e-I)\) when \(L>0\).
The source calculation of Proposition~\ref{calcs:D4.20} through \eqref{calc:200c} therefore
holds with allowance \(L\). We use \eqref{calc:201b}, \eqref{calc:201e} for the
compact differential since \(A>e>4e-D_0\). For \(B\le I\)
the scalar second minor in \eqref{calc:201e} vanishes by \(M+I>4B\),
and \eqref{calc:192a}--\eqref{calc:197a} apply with the trace gain \(I\) as in Proposition~\ref{calcs:D4.20}.
When \(u<0\) all shifts are external and the positive-weight
transfer of Proposition~\ref{calcs:D4.20} is enough.

For \(I<B<f+I/2\) without a dominating scalar use
\eqref{calc:200d}--\eqref{calc:200f}. Here \(r<f,\ p'>0,\ 2p'>u+e-I\)
and \(d_*<u+e-I\). Thus the entire fourth-norm calculation
works with allowance \(L\), including \eqref{calc:200f} by
\(2f-I>u+3(B-I)\). For \eqref{calc:200e} one only needs test
ordinariness of \(T_2\), which follows from
\(B>\rho=\epsilon+2(B-I)\) since \(d_*<I\).
The odd constant projection likewise uses just \(B>\rho\).
In particular the precision \(2\rho<I\) is unnecessary.
This completes the case \(q=0\).

\proofstep{1}{The remaining dominating scalars}\hypertarget{proofstep:4939850}{} 

Keep Proposition~\ref{calc:200} with \(D_0>3e,\ f<I<e\), and assume
\begin{equation}\label{calc:204b}
\fitmath{.86\linewidth}{q\ne0,\quad M=h>\max(D_0,t),\qquad I<B<f+I/2 .}
\end{equation}
As in the unshifted calculation, restrict to
\(D_0<4f+I,\ D_0\le2e+2f\)
by Proposition~\ref{calcs:D4.16} and \eqref{calc:190a}. Thus \(I>f>e/2,\ A>e\).
We use \(a=B-I,\ r=I/2+a,\ \ell=r/2,\ W=A+\ell,\ \Gamma=I/2,\)
\(p'=f-r>0,\ g=M-D_0,\ \epsilon=u-g,\ m=M-A\).
Put
\begin{equation*}
\fitmath{.987\linewidth}{d_*=\epsilon+a,\quad \rho=\epsilon+2a,\quad
 H_0=4B-M-I=\rho-2p',\quad L=\max(0,u+e-I).}
\end{equation*}
Here \(2f-I>u+3(e-I)\), \(3u+3(e-I)<I\), and
\(d_*<I/3,\qquad \rho<\min(2f-I,r),\qquad H_0<a<I.\)
In particular \(\rho<f<I\), but \(2\rho<I\) will not be needed.

\proofstep{2}{Second minor and fourth norm corrections}\hypertarget{proofstep:4940692}{} We verify the two changes to the argument of Proposition~\ref{calc:200}. 

We use \eqref{calc:200c} with allowance \(L\), as for the unshifted test.
The proof of \eqref{calc:200e} holds since \(r<f\) and
\(2p'>u+e-I\). The polar in the second minor is above
\(M/2\) by \(f>\rho\), and \(2Y+\Gamma>M/2\) by \(r>\rho\).
Its centre value is test-ordinary by \(B>\rho\).
The expansion and localization through \eqref{calc:200e} therefore
apply unchanged, retaining \(q N_H T_2(x_*)\) at the centre.
Indeed \(M-\rho>M/2,\ 4X>\rho\) by \(\rho<f\) and
\(X=(I-\epsilon)/2,\ \epsilon<I/3\).
The calculation of the fourth norm and \eqref{calc:200f} requires
only \(d_*\le L,\ 2p'>d_*,\ r>d_*\), the three strict
bounds in the proof of \eqref{calc:200f}, and \(I>2L\).
For the odd terms in testing \eqref{calc:200f} use \(2A>3B+\epsilon\)
by \(M>3e\). In the constant projection use precision
\(>2d_*\) in the even numerator and \(>\rho\) in the odd
one, both available since \(B>I>\max(2L,\rho)\).
Thus the only remaining arithmetic phase is
\(\psi_F(q N_H T_2(x_*))\), with signs immaterial at
deficit \(\rho<e\).

The odd constant projection contributes, exactly as in
\eqref{calc:197f} before the final norm conversion,
\begin{equation*}
\fitmath{.987\linewidth}{\psi_R\left(\frac{\alpha q\delta_R}{n_R+n_d}\right).}
\end{equation*}
The additional compact phase from \eqref{calc:201a} is
\(\psi_F(qE_2(V_D))\), where
\(z=\beta+q,\ Q=N_{E/D}(\beta+d),\ V_D=\alpha z/Q\).
Indeed \(A>e>4B-M\), and \eqref{calc:154b} is needed only when
\(t<4B\). For \(t>4B\) the displayed extra phase is one.
We use the full numerator and two genuine scalar endpoints at
\(q\) in \eqref{calc:170a} as in \eqref{calc:197a}. If \(\rho<0\) all three
phases are one by \eqref{calc:200e} and \(H_0<\rho\).

\proofstep{3}{Isolating the relative norm}\hypertarget{proofstep:4942464}{} 

Suppose \(\rho\ge0\). Put
\(V_0=(m-r)/2,\ z_E=\beta+d,\ z_D=\beta+N_{E/D}r_d\).
Let \(\Delta\) represent
\(\psi_D(z_D N_{E/D}y)\) on \(v y>V_0\) as in \eqref{calc:194g}.
Write \(a'\) for the raw ordinary coefficient of \(\kappa_D\)
even when \(d_*<0\), so \(v a'=-A-r\).
With \(y_0=\Delta/z_E\), \eqref{calc:130b}--\eqref{calc:130c} give
\begin{equation*}
\fitmath{.987\linewidth}{v y_0=V_0,\qquad
 N_{E/D}\Delta\equiv-a'z_D
                            \quad\text{to relative order }\ge\ell .}
\end{equation*}
Test \eqref{calc:127b} on \(v y\ge m/2-\rho/4>Y\).
The second-minor substitution gains
\(I-f+a-\rho/2=I-f-\epsilon/2>0\) beyond the cutoff.
The trace to \(D\) reaches \eqref{calc:131f} by \(r>\rho\).
Retain the two trace norms to \(H\) as in Corollary~\ref{calcs:D4.17}. Their
arguments have orders at least \(M/2-H_0/4,-H_0/4\),
respectively, within \eqref{calc:130b} by \(H_0<B\).
Consequently with \(G=d_H(q)-d_H(1)r_d\),
\begin{equation}\label{calc:204c}
\fitmath{.86\linewidth}{v(x_*-x_a-y_0-G/z_E)>V_0+\rho/4 .}
\end{equation}
Here and in this substitution any sign convention on the
norm representatives gives the same precision since \(e>\rho\).
The second minor of \(G/z_E\) has order at least \(M-2B+I\)
by the product bound and \eqref{calc:127d}, hence exceeds \(M/2\)
since \(I>H_0\). Also \(v(G/z_E)\ge M/2-B\ge V_0\).
The minor of \(x_a\) has order at least \(2X+I>M/2\).
All polars against \(x_a\) or among increments of order
\(\ge V_0\) exceed \(M/2\) by the polar bound in \eqref{calc:200e}.
The pure error in \eqref{calc:204c} has minor order
\(>2V_0+\Gamma+\rho/2=M/2\).
The polar in the final quadratic norm gains \(B>\rho\).
Thus only \(q N_H T_2(y_0)\) remains.

Let \(w_q=d_H(q)\), \(r_w=r_{w_q}\in RH\) by \eqref{calc:127d},
\(b_w=N_{E/D}r_w\in R\), and
\begin{equation*}
\fitmath{.987\linewidth}{x=\frac{z_D b_w}{Q},\qquad v x=M/2-B .}
\end{equation*}
We claim
\begin{equation}\label{calc:204d}
\fitmath{.86\linewidth}{\psi_F(qN_H T_2(y_0))
    =\psi_D(d_1^2 x)\,\psi_D((a'-\alpha)x).}
\end{equation}
We first apply \eqref{calc:130b} since \(2V_0+\Gamma=(M-\rho)/2>(M-B)/2\).
Replace \(w_q T_2(y_0)\) by \(T_2(r_w y_0)\) as in \eqref{calc:197d}
with margin \(I-r-\epsilon/2=(I-\rho)/2>0\).
In \eqref{calc:148h} the trace to \(D\) reaches \eqref{calc:131f}, since
\(2v(r_w y_0)+2\ell+A=M/2-B>0\).
Its phase is
\(\psi_E(d_1 r_w y_0)=\psi_D(d_1^2 x)\)
by the additive law of \(\Delta\), as
\(v(d_1r_w/z_E)=m/2-\rho/4>V_0\).
The second term of \eqref{calc:148h} is \(\psi_D(-a'x)\),
since its deficit is \(H_0/2<\ell\). Its sign is immaterial.

For the final norm let \(S=T_1(r_w y_0)\),
\(j_0=3B-M/2-A\). We have
\(v S\ge-j_0/2\), \(v\Tr_D x\ge2B-j_0\).
If \(j_0<0\) both the norm of \(S\) and
\(\psi_D(\alpha x)\) are trivial in the character.
Otherwise \(2j_0=H_0-2p'<r\). For \(v b\ge-B-j_0/2\),
the law of \(\Delta\) gives
\(\psi_H(b S)=\psi_F((\Tr_D x) N_H b),\)
since \(v(br_w/z_E)-V_0\ge(r-2j_0)/2>0\).
We use \eqref{calc:130b} at \(z'=\Tr_D x\) if
\(v z'\le2B\). Its domain holds since \(2j_0<B\)
when \(v z'\le2B\). More explicitly if
\(j'=2B-v z'\le j_0\), the required bound is
\(v b>(-2B+j'-B)/2\). Duality makes \(S\) agree with
the representative modulo \(v>j_0/2\).
The norm thus gives \(\psi_F(-\alpha z')\), by \eqref{calc:130c}
and \(B>j_0\). If \(v z'>2B\), test instead on \(v b\ge-B\)
to get \(v S>0\), with the same conclusion. This proves \eqref{calc:204d}.

\proofstep{4}{The odd displacement and the compact unit}\hypertarget{proofstep:4945946}{} 

We use \eqref{calc:131f} on \(d_1x\), whose order is
\(-I/2-\rho/2>-A/2\). The norm of its relative trace
is killed by \(2f-I>\rho\), so
\begin{equation}\label{calc:204e}
\fitmath{.86\linewidth}{\psi_D(d_1^2x)
          =\psi_R(N_{D/R}(d_1x))
          =\psi_R\left(\frac{\delta_R\alpha q}{n_R+n_d}\right).}
\end{equation}
Indeed \eqref{calc:166e}'s additive test on this closed ideal
gives \(N_{D/R}d_1\equiv-\delta_R\) to relative order
\(>\rho\): duality gives relative error \(>\rho/2\)
in \(d_1\), and the relative norm doubles it by \(f>\rho\).
Both \(b_w^2\) and \(N_R b_w\) agree with \(\alpha q\)
up to sign to relative order at least \(I\).
For the norm use \(N_R b_w=N_H N_{RH/H}r_w\),
\eqref{calc:127d}'s quadratic precision \(I/2\) doubled by the
outer norm, and \(N_H w_q\equiv-\alpha q\) to precision \(B\).
The square follows by the trace gain \(I\).
Likewise \((N_{E/D}r_d)^2\) agrees with \(n_d\)
to precision \(I\). The relative norm of \(z_D\)
therefore agrees with \(n_R+n_d\) to precision
\(\min(f,I)>\rho\). The relative norm of \(Q\) agrees with \((n_R+n_d)^2\)
by the same calculation on the two conjugate factors.

For the second phase of \eqref{calc:204d}, \(2v x=M-2B>B>r\). The first two increments of \(N_D(1+x)\)
are ordinary for \(\kappa\), the other two have order
\(>2B\), by \(M>3e,\ A>e\). Therefore
\begin{equation}\label{calc:204f}
\fitmath{.86\linewidth}{\psi_D((a'-\alpha)x)
                =\psi_F(\alpha E_2(x))
                =\psi_F(qE_2(V_D)).}
\end{equation}
For the last equality one need only work through deficit
\(H_0=4B-M-I<\min(I,e-I,f)\).
In \(E_2(b_w y)\), multiplication of \(E_2(y)\)
by \(N_R b_w\) is exact in the relative trace norm,
and costs at most an error of gain \(2I\) over twice
the product order in the other term, by
\(b_w^2+N_R b_w=b_w\Tr_R b_w\).
Thus it suffices to replace \(z_D/Q\) by \(z/Q\)
inside \(E_2\). Replace \(Q\) by \(n_R+q^2+N_H c\)
to relative order \(\ge f\), from the relative equation
and the gain \(B\) on the test trace. The resulting two
arguments differ by an element of \(R\).
Its second minor gains \(\min(2I,e)>I+H_0\) by the
trace-square identity, and the polar gains \(A>I+H_0\).
This proves \eqref{calc:204f}.

Equations \eqref{calc:204d}--\eqref{calc:204f} give exactly the two missing compact
phases. The transfer and the signed descent of Proposition~\ref{calc:200}
settle the remaining case \eqref{calc:204b}.
\end{proof}

\begin{proposition}[Combined fourth coefficients below the source break]\label{calcs:D4.26}
In the least arithmetic tower of Proposition~\ref{calcs:D4.18},
put \(I=i/2\), \(C=l/4\), \(B=j/2\), and \(D_0=s/4\).
The signed comparison holds for all scalar translates if
\[
 D_0>3e,\qquad D_0\ge3C+I,\qquad I<C<B<C+I/2.
\]
This includes equality at the least arithmetic relative break
and removes the additional depth inequality of
Proposition~\ref{calcs:D4.18} in this test range.
\end{proposition}
\begin{proof}
Put \(A=I+C\). In the joint calculation we group the two
surviving fourth terms before taking any squares.

\proofstep{1}{Centre and residual terms}\hypertarget{proofstep:4949501}{} 

By Proposition~\ref{calcs:D4.18} we may assume \(D_0\le 2C+B+I<4C+I\),
so the genuine polynomial displacement is \eqref{calc:149b}.
For the scalar calculation through \eqref{calc:191h}, use
\eqref{calc:199b} as in Proposition~\ref{calcs:D4.18}, taking its
boundary case when \(D_0=3C+I\). The uses of \(B\le C\)
in the joint and compact calculations
are replaced below. For the list in \eqref{calc:191c} use \eqref{calc:174e} in
the last quadratic extension. Its relative square precision
\(C-\ell\) gains \(\ell\) on tracing, as required in \eqref{calc:191d}.
The compact transport unit of order \(>D_0-2C\) is ordinary
also by \eqref{calc:201b}. The compact differential uses \eqref{calc:201e}, since
\(4B-k<B<A\). Thus \eqref{calc:191m} asks for the constant projection
of \(\kappa=\omega_{H/F}\) together with the extra factor
\(\psi_F(-q E_2(V_D))\), where
\begin{equation*}
\fitmath{.987\linewidth}{z=\beta+q,\quad p=\Tr_H c,\quad n=N_Hc,\quad
  Q=z^2+pz+n,\quad V_D=\alpha z/Q,\quad v\alpha=-2B .}
\end{equation*}
As in \eqref{calc:199d}, use the same comparison at \(c=0\) when
\(q\ne0\), and divide by that reference. At the zero input the extra quadratic character kills the
source norm by \(M-2B+A>2B,\ 2(M-2B)>2B\).
The inverse-coefficient estimates of \eqref{calc:170b} use \(A>B\). If the test already has
the common coefficient above \(4j\), then \(M>4B\) and
all new factors below are trivial.

Put \(d=q+c,\ M=\max(D_0,-v d),\ \lambda=M+v d\).
The scalar is absent or dominates both depths. Write
\begin{equation*}
\fitmath{.987\linewidth}{\begin{gathered}
 b_0=B-C,\qquad v_0=M-3C-I,\qquad
 r=B-I/2=2\ell,\quad \Gamma=I/2,\quad W=A+\ell,\\
 p'=C-r=I/2-b_0>0,\quad m=M-2C,\quad
 X=(M-A-C)/2,\quad Y_J=(M-W)/2,\\
 V_0=X+p'/2=(M-A-r)/2,\quad
 d_0=2C+B+I-M=b_0-v_0,\quad
 \rho=2C+2B-M=B-I+d_0 .
\end{gathered}}
\end{equation*}
Here \(I+v_0>3b_0\) by \(M>3B\), so
\begin{equation*}
\fitmath{.987\linewidth}{d_0<2p',\qquad 2d_0<I,\qquad d_0<B-I,\qquad
  \rho<r<C,\qquad 4V_0=M-I-\rho=M-B-d_0 .}
\end{equation*}
In particular \(v_0+\lambda>0\) by the depth gap.
We use the centres \(x_*,x_a,x_b=x_*-x_a\) of \eqref{calc:191i}
with \(z_E=\beta+d\). That estimate holds with
\(D_1=\Gamma+C-\ell=A-B+\ell\) by \eqref{calc:174e}, since
\(A+r-2B=p'>0\). Thus \(v x_b\ge V_0\) and
both centres have order \(\ge X+\min(p',\lambda)/2>C/2\).

The cube substitution is strict since
\(M-W-3X=(p'-v_0)/2\), with the extra centre gain when
\(v_0=0\). For the fourth norm the required gain above
\(4X\) is \(M-\lambda-B-4X=I-b_0-v_0-\lambda\).
The odd mixed terms gain \(W-B\), the middle mixed terms
\(\Gamma+p'=I-b_0\) by expanding in \(x_b/x_a\) or
\(x_a/x_b\), and the substitution in the pure \(x_a\)
term gains \(D_1\). This leaves just the pure \(x_b\) term.

For clarity, \eqref{calc:191j} now gives
\begin{equation*}
\fitmath{.987\linewidth}{U=T_2(x_*)=\mathcal X_d+Z+\epsilon,\qquad
 Z=T_2(x_b),\quad vZ\ge m-b_0,\quad v\epsilon>M/2.}
\end{equation*}
Indeed above \(m\) the errors gain at least
\(\min(\ell-b_0,C,M-2C-2I)>(4C-M)/2\) as in Proposition~\ref{calcs:D4.18}.
Here \(2(m-b_0)>M-B\), and
\(2Y_J+\Gamma-M/2=(p'+v_0)/2>0\).
Thus both test increments are ordinary by \eqref{calc:148d},
and the ground second increment is ordinary by
\(m-b_0+B=m+C>M/2\) and \(M-B>M/2\).
The expansion of \eqref{calc:126c} retains \(qN_H U\).
Indeed \(3X+W-B,4X>M/2\), the source norm reaches
the midpoint by the strict centre bound at \(v_0=0\),
and the five higher-degree inequalities preceding \eqref{calc:191k}
hold with \(C\) in place of \(e\), by direct substitution
of \(M=3C+I+v_0,\ W=A+\ell\). For instance the
sixth-degree margin is \(2v_0+\ell>0\), and
\(\Gamma\ge W-B-C\).
On the residual ideal \(4Y_J+B-M=C-I/2+v_0>0\).
In \(N_H U\) the mixed terms are killed since
\(2(m-b_0)+B>M\). Thus after removing the same
\(D(d)C(d)\) as in \eqref{calc:191m}, the remaining arithmetic
factor is
\begin{equation}\label{calc:205a}
\fitmath{.86\linewidth}{\psi_H(-c T_4(x_b))\,
 \psi_F\!\left(-q\big(\Tr_H T_4(x_b)+N_H Z\big)\right).}
\end{equation}
Write \(S=\Tr_{E/D}x_b,\ T=N_{E/D}x_b\).
The fourth coefficient of \(E/F\) through the two towers
gives
\begin{equation}\label{calc:205b}
\fitmath{.86\linewidth}{\Tr_H T_4(x_b)+N_H Z
                       \equiv E_2(T)\pmod{v>M}.}
\end{equation}
In fact the omitted term on the left is the trace of
\(T_1\overline{T_3}\). On the right use the displayed
fourth-coefficient identity before \eqref{calc:120e}. The omitted
terms gain above \(4V_0\) at least
\(\min(2(W-B),4\ell,A)>I+\rho\).
This avoids replacing a squared minor by a minor of a
square, which could lose precision here.

\proofstep{2}{Three summands in the relative norm}\hypertarget{proofstep:4954200}{} 

For \(\rho<0\), \eqref{calc:205a} is already one by \eqref{calc:205b} and
\(d_0<0\). Suppose \(\rho\ge0\). Put \(w=N_{E/D}r_d\)
and \(z_D=\beta+w\), and let \(a'\) be a raw coefficient of
\(\kappa\circ N_D\) with \(v a'=-A-r\).
As in \hyperlink{proofstep:4736138}{Step~8} of Proposition~\ref{calc:191l}, \(w\) agrees with \(d\) to relative precision
\(\ell\). We use \eqref{calc:194c} just for the additive identity
\begin{equation*}
\fitmath{.987\linewidth}{\psi_D(\rho_\alpha y)=\psi_F(\alpha N_D y)
         \quad(vy\ge (B-d_0)/2),\qquad
                    v\rho_\alpha=-A-B/2 .}
\end{equation*}
Indeed in \(R/F\) the input \(N_{D/R}y\) has order
\(\ge B-d_0>B-I/2\), and the adjoint in \(R\) has order \(-B-I\).
As in \eqref{calc:194c}, multiply that coefficient by
\(\pi_R^{2I}\) to normalize the raw character in \(R\).
The intrinsic height is then \(2B\), so in \(D/R\)
\eqref{calc:130b} requires \(4v y>2B-2C\), which holds
since \(d_0<C\).
We use \(r_\alpha,r_q\in D\) with square and relative
norm precision \(C\) as in \eqref{calc:191g}. We claim
\begin{equation}\label{calc:205c}
\fitmath{.86\linewidth}{T\equiv
        d_1r_\alpha/z_D+\rho_\alpha/z_D+V_D
                      \pmod{v>2V_0+\rho/2}.}
\end{equation}
The three lower bounds over \(2V_0\) are
\(0,(B-I)/2,p'\), respectively.

Test \eqref{calc:127b} on the closed ideal
\(v y\ge(M-A-\rho/2)/2>Y_J\). As in \eqref{calc:199d}, keep
\(G=d_H(q)-d_H(1)r_d\), taking \(d_H(0)=0\),
and use \eqref{calc:130b} on the norm with coefficient \(z_D\)
to obtain \(\Delta\). Indeed the substitution margin
\(D_1-(A-B)=\ell>\rho/2\) suffices in \eqref{calc:148h}.
The trace to \(D\) of \(r_d y\) reaches \eqref{calc:131f}
by \(r>\rho/2\). For the two traces to \(H\) the
margin in \eqref{calc:130b} is \((A+r-B-\rho/2)/2>0\).
The relative norm test requires \(v y>V_0\).
By closed-ideal duality,
\begin{equation*}
\fitmath{.987\linewidth}{v(x_b-(\Delta+G)/z_E)>V_0+\rho/4,\qquad
 v(G/z_E)\ge V_0+p'/2 .}
\end{equation*}
Thus in \(T\) the pure error gains \(>\rho/2\)
and the mixed products gain \(\ell>\rho/2\).
By \eqref{calc:130b}--\eqref{calc:130c},
\(N_{E/D}\Delta\equiv-a'z_D\) to relative order
\(\ell\), and \(N_{E/D}G\) agrees with
\(-\alpha(q+w)\) to order \(\ge -M-2B+\ell\),
using the relative trace on the mixed term. Hence
\begin{equation*}
\fitmath{.987\linewidth}{T\equiv -a'/z_D-\alpha(q+w)/Q
                          \pmod{v>2V_0+\rho/2},}
\end{equation*}
since \(Q=N_{E/D}z_E\) and \(z_D^2\) agree to
relative order at least \(\ell\).

Now test \(\kappa\circ N_D\) on
\(v y\ge r-\rho/2=(B-d_0)/2>r/2\).
The trace, second minor and fourth norm are ordinary
over the ground field, with respective orders at least
\(2B+p'-\rho/2,2B-\rho,2B-2d_0\), all above \(B\).
The third term is killed by \(A+3(r-\rho/2)>2B\).
Moreover \(\psi_F(\alpha E_2(y))=\psi_D(d_1r_\alpha y)\)
by the relative substitution of \eqref{calc:191g} with margin
\(C-\rho>0\). Duality gives
\begin{equation*}
\fitmath{.987\linewidth}{v(a'-\alpha-d_1r_\alpha-\rho_\alpha)
                                      >-A-r+\rho/2 .}
\end{equation*}
Combining the two displays gives \eqref{calc:205c}, since
\(z_D+q+w=z+2w\) and changing signs gains \(e>\rho/2\).

\proofstep{3}{The minor and the test norm}\hypertarget{proofstep:4957280}{} 

Set
\begin{equation*}
\fitmath{.987\linewidth}{D_2=q^2-n,\quad P_2=N_R(Y+D_2),\quad
     J_0=B_0+(N_H d)^2,\quad C_0=N_R\delta_R .}
\end{equation*}
Both denominators have order \(-4M\). At weight \(-2M\)
we have
\(N_{D/R}z_D\equiv Y+D_2\pmod{v>-2M+\rho}.\)
In fact the mixed term and replacing the relative norm
of \(w\) by its square gain \(C\), replacing \(w^2\)
by \(d^2\) gains \(2\ell=r\), and replacing \(d^2\)
by \(D_2\) gains \(B\). In particular \(N_D z_D\) and
\(P_2\) agree with \(J_0\) to relative order at least \(I\),
by the outer trace and \(2r>I\).

In \eqref{calc:205c} the minors add through order \(M\). Indeed the
polar gain is \(A>I+\rho\) and the pure error gains
\(>I+\rho\) above \(4V_0\). The first minor is
\begin{equation*}
\fitmath{.987\linewidth}{E_2(d_1r_\alpha/z_D)
     \equiv -\alpha\Tr_R\frac{\delta_R}{Y+D_2}
     =-\alpha\frac{aD_2+L}{P_2}\pmod{v>M}.}
\end{equation*}
We use \eqref{calc:191b}, the relative norm precision \(C>\rho\),
and the outer trace gain \(I\). The norm of the relative
trace gains \(2C>I+\rho\).
For the second minor, if \(q\ne0\), two applications of adjunction give
\begin{equation*}
\fitmath{.987\linewidth}{\begin{aligned}
 \psi_F(qE_2(\rho_\alpha/z_D))
    &=\psi_D(d_1r_q\rho_\alpha/z_D)
      =\psi_F(\alpha N_D(d_1r_q/z_D))\\
    &=\psi_F(\alpha C_0 q^2/J_0).
 \end{aligned}}
\end{equation*}
The first substitution again has margin at least \(C-\rho\),
and \(v(r_q\rho_\alpha/z_D)+A/2=(M-A-B)/2>0\).
The second input has exactly order \((B-d_0)/2\).
The last argument has order \(-2d_0\) and
\(I>2d_0\). The third minor is precisely the extra one
of \eqref{calc:201e}. Thus \eqref{calc:205b} accounts for all three scalar phases.

For \(c\ne0\), put \(t=-v c\) and
\(d_c=d_0-(M-t)\). If \(d_c<0\), the first phase
in \eqref{calc:205a} and the following ground phase are both one.
Otherwise
\begin{equation}\label{calc:205d}
\fitmath{.86\linewidth}{\psi_H(-c T_4(x_b))
                    =\psi_F(-\alpha C_0 n/J_0).}
\end{equation}
In fact \(\rho>d_c\), \((B-I)/2>d_c/2\) and
\(p'>d_c/2\), so in \eqref{calc:205c} the first term alone represents
\(T\) to relative order \(>d_c/2\). Taking \(N_D\)
improves this to \(>2d_c\) since \(I>2d_c\).
Hence \(N_H T_4(x_b)=N_D T\) agrees with
\(C_0\alpha^2/J_0\) to that precision. Apply \eqref{calc:130b}
at one to \(-cT_4(x_b)/d_H(1)\), of order
\(\ge-d_c>-B/2\), and use \(N_Hd_H(1)\equiv-\alpha\)
to relative order \(B\). This gives \eqref{calc:205d}.

\proofstep{4}{Constant projection}\hypertarget{proofstep:4959797}{} 

We use the scaled basis of \eqref{calc:191m}. At weight \(-4M\)
the old polynomial \(P(-d)\) agrees with \(P_2\) to
relative order \(>\rho\) since \(C,B>\rho\).
In the displacement retain the full quadratic term.
The mixed part \(\Tr_R(\delta_R\bar p_0)\)
of \(h_2\) gains at least \(C\) above \(m\) after
multiplication by \(d^2/P(-d)\). Thus
\begin{equation}\label{calc:205e}
\fitmath{.86\linewidth}{\mathcal X_d\equiv d\frac{a D_2+L}{P_2}
                      +\frac{C_0 D_2}{J_0}
                       \pmod{\operatorname{wt}>2B}.}
\end{equation}
For the second term the necessary precision is at most
\(2d_0<I\), since its weight is at least \(2B-2d_0\).
All terms have weight \(\ge m>B\). The normalized
old polynomial is ground to relative order \(>\rho\),
also above by \(c^4\equiv n^2\) to relative order \(B\).
As in \eqref{calc:191m} the constant projection therefore replaces
\(d\) in the first term by \(q\), since \(m+B>2B\).
Subtract the same projection at \(c=0\) when \(q\ne0\).
If \(\rho<0\) the displacement is already killed by
\(m>2B\), and \(V_D\) has order at least \(2V_0\),
so its scalar minor is killed too.

Finally \(\kappa\) applies its ordinary coefficient
\(\alpha\) to this projected difference. The odd term of
\eqref{calc:205e} is exactly the first minor after multiplication by
\(q\), and the even term splits into the second minor and
\eqref{calc:205d}. Signs of these phases are immaterial since the
arguments have orders at least \(-\rho\) or \(-2d_0\),
both above \(-e\). The remaining factor is the scalar
minor at \(V_D\), with the same sign as in \eqref{calc:201e} after
taking the quotient. This proves \eqref{calc:205a} agrees with the
compact comparison, including its reference. The signed
descent used in \eqref{calc:191n} and in the boundary case of
Proposition~\ref{calcs:D4.18} applies unchanged.
\end{proof}

\begin{corollary}[The signed correspondence above \(12e\)]\label{calcs:D4.27}
Let \(F\) be a finite extension of \(\mathbf Q_2\) and put
\(e=v_F(2)\). For odd minimum Swan \(s>12e\), the bijection
of Proposition~\ref{calc:146h} gives a two-sided correspondence
of supercuspidal classes. It preserves the determinant and
every signed test of ranks one and two on the scalar orbits.
The passage to general Weil--Deligne parameters is separate.
\end{corollary}
\begin{proof}
The construction, inverse, scalar comparisons and unramified
quadratic comparisons are those of Proposition~\ref{calcs:D2.28}. We verify exhaustion
for the additional tests. One can assume \(s<16e\) by Proposition~\ref{calcs:D2.7}.

For equal increments use \(a=w/3<2e\) by \eqref{calc:140a}, so \(s>2w\)
and Corollary~\ref{calcs:D4.8} applies. In a strict pair use \eqref{calc:189f}, with all
depths and breaks in the resulting scale. The first quadratic
has break \(i=2I\le2e\). Let \(l=4C\) be the least \emph{arithmetic}
relative inducing break, and \(j=2B\) the least test break.
Write
\begin{equation*}
\fitmath{.987\linewidth}{S=s-2i,\quad D_0=s/4,\quad F_*=C+I/2.}
\end{equation*}
Thus \(S\ge3l,\ D_0\ge I+3C\). If \(S>3l\), then \eqref{calc:134b}
and \eqref{calc:140b} give \(l=b'>i\), with \(b'\) the compact
relative break. If \(S=3l\), then \(l=(s-2i)/3>i\),
including the induced realization of a primitive relative
block. In this case the compact relative break can be larger
and no equality of these two breaks is used. In both cases
\(D_0>3I\), so the relative construction is \eqref{calc:137b}.
The scalar moves of \eqref{calc:149a} leave either no separate scalar
or a scalar dominating both terms. They preserve the least
arithmetic inducing breaks by twisting and inverse twisting.

If \(S>4l\), apply Proposition~\ref{calcs:D4.16}, and \(S=4l\) is impossible.
For \(3l\le S<4l\) the order \(C=I\) would give
\(l=2i\) even. The only even quadratic break over the
first field is \(4e\), so \(i=2e\) and \(s\ge16e\),
already excluded. The remaining division is as follows.

\noindent\(\bullet\)\enspace For \(C<I\), use Proposition~\ref{calcs:D4.25}, including \eqref{calc:195a}--\eqref{calc:197a}
  at the maximal first break.

\noindent\(\bullet\)\enspace For \(I<C\) and \(B\le C\), apply Proposition~\ref{calcs:D4.18},
  using its first case for \(S>3l\) and its boundary case for \(S=3l\).

\noindent\(\bullet\)\enspace For \(I<C\) and \(C<B<F_*\), use Proposition~\ref{calcs:D4.18} when
  \(D_0>2C+B+I\) and \eqref{calc:205a}--\eqref{calc:205e} otherwise.

\noindent\(\bullet\)\enspace At \(B=F_*\) use Proposition~\ref{calcs:D4.24}, and above \(F_*\) use Proposition~\ref{calcs:D4.22}.

All of these are identities for the signed normalized quotients.
The source references agree by Proposition~\ref{calcs:D2.28} and
the test references by the rank-two correspondence.
Proposition~\ref{calcs:D4.1} applies the cubing argument of
Proposition~\ref{calcs:D3.50} also to a further tame step with an
already induced test. Cubing is injective on the discrepancies
of two-power order, so the signed values agree over \(F\).

To recover the full factors, move any scalar twist of the
source to the test on both sides. Write \(t_F\) for half the
Swan conductor of the resulting rank-two test over \(F\),
using the original \(s\). The depths \(s/4\) and \(t_F\)
are distinct by parity. On the higher break group the
smaller-depth factor is trivial and the other has no fixed
vectors. Thus the tensor has just the higher break and
Artin conductor \(8+8\max(s/4,t_F)\), the compact conductor
by Lemma~\ref{calcs:D1.1}. The Euler factors are one by
Lemma~\ref{rev-unequal-ranks}. By determinant compatibility
one can first make the inputs unitary by matching unramified
twists. The signed value and conductor then determine the
same \(\varepsilon\)-factor in the spectral parameter, and
undoing the twists translates that parameter.
Changing the additive character gives the same multiplier
by determinant compatibility.
\end{proof}

\subsection{Smaller breaks and the common minor}

\begin{proposition}[Smaller test breaks above \(10e\)]\label{calcs:D4.28}
For a strict pair at odd \(s>10e\), use the least arithmetic
relative break \(l=4C\), first break \(i=2I\), and test
break \(j=2B\) in the induced scale. If
\[
 I<C,\qquad B<C+I/2,
\]
then the signed comparison holds on the entire scalar orbit,
including the higher-test endpoint \(M=3B\).
\end{proposition}
\begin{proof}
We first record the extent of the compact law \eqref{calc:201a}.
Throughout the strict pair calculation with \(s>10e\)
odd, \(D_0>3I,\ D_0\ge3C+I\), put \(P=M-2B\) and
\(M=\max(D_0,t,h)\). The conclusions \eqref{calc:201a}, \eqref{calc:201b}
hold throughout \(v x\ge P\). Indeed their proof allows
any real lower bound \(e'\) for \(v_F(2)\) with
\(\max(I,C)\le e'<D_0/3\), replacing \(e\) in the
estimates and \(m_0\). No endpoint need be attained by a
scalar height. If \(D_0>3B\), take \(e'=\max(I,C,B)\).
If \(D_0<3B\), take
\begin{equation}\label{calc:207a}
\fitmath{.86\linewidth}{\max(I,C,(D_0-B)/2)<e'<D_0/3 .}
\end{equation}
In the latter case \(D_0-2e'<B\le P\) since \(t\ge3B\).
Equality \(D_0=3B\) is impossible by parity.
For \eqref{calc:201e}, \eqref{calc:201f} the scalar norm comparison must still
be checked at the actual \(B\).

By Proposition~\ref{calcs:D4.18} it suffices to take \(C<B<C+I/2\)
and \(3C+I\le D_0\le2C+B+I\). Then \(A>B\) and
\(D_0>3I\). Repeat \eqref{calc:205a}. The scalar list and transport
require only \(D_0\ge3C+I,\ v_F(2)\ge B\), using
Proposition~\ref{calcs:D4.18} at equality. At the compact unit \(V\) of \eqref{calc:201a},
\(vV\ge P\), \(2P+A-M\ge A-B>0\).
When \(q\ne0\) we have \(M>3B\), and \eqref{calc:201c} has gain
\(\min(L+I,2L)>B\), since \(L\ge C\). This proves \eqref{calc:201e}
including the correction of the scalar second minor.
For the test in the upper order \(k=D_0<t\), the
estimates of \eqref{calc:154c} use \(t\ge3B,\ \delta=t-k>0\)
with \(u=B\). In particular \(t-2B+3\delta+B>2B\)
and \(2(t-2B)+\delta>t-B\). Both test quotients
are one by \eqref{calc:170b}. This also covers \(M=t=3B\).
The common-coefficient case \(t>4B\) uses the usual
undisplaced test.

For \(M>3B\) the remainder of \eqref{calc:205a} applies without
change. If \(M=3B\), necessarily \(q=0,\ M=t>D_0\).
With \(b_0=B-C\) this gives
\begin{equation*}
\fitmath{.987\linewidth}{I/3<b_0<I/2,\qquad v_0=3b_0-I>0,\qquad
 d_c=d_0=I-2b_0=2p',\qquad \rho=C-b_0.}
\end{equation*}
We still have \(2d_0<I,\ d_0<B-I,\ \rho<r<C\).
The strict centre, residual and duality inequalities
through \eqref{calc:205c} are unchanged. In particular the possible
fourth term in the test is already retained in \eqref{calc:205a}.
The only lost strict inequality in \eqref{calc:205d} is
\(p'>d_c/2\) for the third term of \eqref{calc:205c}. But in this
order \(vV=M-2B+(M-D_0)=2V_0+p'+(M-D_0)\).
This restores the strict gain, so \eqref{calc:205d} and the constant
projection \eqref{calc:205e} give the assertion also at this endpoint.
\end{proof}

\begin{lemma}[A common minor calculation below the last source break]\label{calcs:D4.29}
Given the preceding scalar matching, reference identities,
and the corresponding localization, the fourth-coefficient
comparison of \eqref{calc:205b}--\eqref{calc:205e} applies to
every \(I<C\), \(B<C+I/2\) with \(\rho\ge0\), including
\(M=3B\). It supplies the individual signed phases and the
additional compact phase at \(V_D\); the norm comparison of
\eqref{calc:199d} is included. For \(\rho<0\), the estimates
of \eqref{calc:199d} and \eqref{calc:205b} suffice without
the additional substitution.
\end{lemma}
\begin{proof}
For \(I<C,\ C<B<C+I/2\) retain \(v_0=M-3C-I\) and \(b_0=B-C\). Put \(d_0=b_0-v_0\), so
\begin{equation*}
\fitmath{.987\linewidth}{2p'-d_0=M-3B,\quad
 \rho=B-I+d_0,\quad r-\rho=I/2-d_0,\quad
 2V_0+p'=M-2B .}
\end{equation*}
In particular \(2d_0<I,\ d_0<B-I,\ \rho<r<C\), also when \(M=3B\). The compact differential needs only \eqref{calc:207a}, \(2P+A>M,\ \min(L+I,2L)>B\) at a dominant scalar, and the inverse gain \(B+t-D_0>B\) if \(M=t=3B\). The initial scalar list is the one checked in the boundary case of Proposition~\ref{calcs:D4.18}, independently of the compact differential. In the joint calculation \(v_0+\lambda>0\) supplies strictness in the cubic and mixed fourth terms. The second-minor error gain \(\ell-b_0\) exceeds \((4C-M)/2\) by \((I/2-b_0+v_0)/2\), and \(2(m-b_0)+B-M=I+v_0-b_0>0\). Thus the test and ground changes made in \eqref{calc:205a} are legitimate at the endpoints too. The remaining fourth term in \(x_b\) must be included before replacing any square.

The comparison \eqref{calc:205b}--\eqref{calc:205e} actually works for every \(I<C,\ B<C+I/2\) with \(\rho\ge0\) after the corresponding localization, hence \eqref{calc:199d} need not be proved separately. Indeed for \(B\le C\) and \(\rho\ge0\) we have
\(2B\ge M-2C\ge C+I\), hence \(B>I\), with the same
\(r,\Gamma,\ell\). Also \(d_0\le B-C\) and \(I+\rho\le2B-C\).
Thus \(d_0<0\) and \(I+\rho<C\), since simultaneous equality
\(B=C,\ M=3C+I\) would require \(D_0=3C+I\) and
\(l=4C=2j\), impossible for odd \(s=4D_0\). The retained pure fourth phase over \(H\) in \eqref{calc:205a} in that case is trivial since \(4V_0+B=M-d_0>M\). Thus this starts from exactly the remainder of \eqref{calc:191k} with the refinement change already justified there. For \(\rho<0\) the estimates at \eqref{calc:199d} and \eqref{calc:205b} suffice without the new substitution.

In both ranges compare the fourth coefficient computed through \(D\) and \(H\). The margins over \(4V_0+I+\rho=M\) are positive by \(4\ell-I-\rho=B-I-d_0>0,\ A-I-\rho=C-\rho>0\) and \(2(W-B)>I+\rho\). This proves \eqref{calc:205b} directly by the identity before \eqref{calc:120e}. In the test at \((M-A)/2-\rho/4\) the two trace norms give \(G=d_H(q)-d_H(1)r_d\), with relative-norm cross terms gaining \(\ell>\rho/2\). Hence \(T\) is given by \(-a'/z_D-\alpha(q+w)/Q\) through \(2V_0+\rho/2\). Now test the pulled-back quadratic character at the closed cutoff \(r-\rho/2\). Its second-minor substitution gains \(C-\rho>0\). The two quadratic adjoints for the fourth term are valid since \(d_0<I/2,\ d_0<C\). This proves the three-term congruence \eqref{calc:205c}. All polar terms disappear in its second minor by \(A>I+\rho\). In the three pure terms respectively use the outer trace at precision \(C>\rho\), the fourth adjoint at exactly \((B-d_0)/2\) with final precision \(I>2d_0\), and the actual increment \(V_D\). These give the odd displacement, the \(q^2\) part of the even displacement and the compact scalar second minor.

For the remaining test phase the necessary deficit is \(d_c=d_0-(M-t)\). If nonnegative, the first term of \eqref{calc:205c} alone controls the norm, since \(B-I>d_c,\ \rho>d_c\) and \(2p'>d_c\) except possibly at \(M=3B\). At equality the valuation of \(V_D\) is \(2V_0+p'+(t-D_0)\), also sufficient. The quartic norm raises the relative precision to \(>2d_c\), so the adjoint at one gives exactly \eqref{calc:205d}. This is the \(-n\) part in \eqref{calc:205e}. At the constant projection keep \(P_2=N_R(Y+q^2-n)\) in the odd term, using only \(J_0\) in the even term. The former needs precision \(>\rho\), supplied by \(C,B,r>\rho\), whereas \(I>2d_0\) suffices in the latter. At \(q\ne0\) subtract all the terms for \(c=0\). This checks the individual signs conditional on the preceding scalar matching and reference identities, including the additional compact phase at \(V_D\).
\end{proof}

\section{Large tests and the equidistant thresholds}\label{sec:end-D4}\runningguide{Part \thepart\quad\S\thesection\qquad Large tests and the equidistant thresholds}

We treat the endpoints at which several conjugate distances
coincide. Here equality in a bound can leave a fourth-order term
in the phase. We determine its contribution before specializing
to the different possible test breaks.

\subsection{Large tests and strict pairs}

\begin{proposition}[Large tests at smaller source depth]\label{calcs:D4.30}
For a strict pair at odd \(s>10e\), let \(I=i/2\),
\(C=l/4\), and \(B=j/2\), with \(l\) the least arithmetic
relative break in the induced scale. Every signed comparison
and every scalar translate agree whenever
\[
 B>C+I/2.
\]
No additional condition \(D_0>3I\) is required.
\end{proposition}
\begin{proof}
The bound \(D_0>3e\) in Proposition~\ref{calcs:D4.22} may be replaced by
\begin{equation}\label{calc:208a}
\fitmath{.86\linewidth}{D_0>\max(5e/2,3I).}
\end{equation}
Here \(I,C\) use the least arithmetic relative break, as in
Proposition~\ref{calcs:D4.22}, and \(B>F_*=C+I/2\). By Proposition~\ref{calcs:D4.16} take
\(I+3C\le D_0<4C+I\). Thus \(C<e,\ l=4C\) is odd and
\(A=I+C<3B/2\). In particular
\(M\ge t\ge3B>2A,\qquad P=M-2B\ge B .\)
We use the genuine displaced relative polynomial of \eqref{calc:149b}
over \(R\) in the strict-pair construction of
Proposition~\ref{calcs:D2.28}, including when \(D_0=I+3C\). Such a presentation at the true coefficient is
available by the reduction of \eqref{calc:189f}, the boundary case
of Proposition~\ref{calcs:D4.18}, and Proposition~\ref{calc:200}.

\proofstep{1}{The unit in the compact differential}\hypertarget{proofstep:4973839}{} 

As in \eqref{calc:207a} apply \eqref{calc:201a} with a real lower bound \(e'\le e\) on
\(v_F(2)\). Its proof uses only \(I,C\le e'\), the two
trace gains and \(D_0>3e'\), without integrality of \(e'\).
For \(D_0>3B\) take \(e'=B\). For \(D_0<3B\) choose
\(\max\{I,C,(D_0-B)/2\}<e'<D_0/3<B .\)
Such a choice exists by \(D_0>3I,\ D_0\ge3C+I\).
Equality \(D_0=3B\) is excluded by parity.
Thus \eqref{calc:201a} applies at every \(v x\ge P\), since
\(P\ge\max(B,D_0-2B)\). It includes the chart tolerance
of relative order \(L=D_0-I-2C\).

For \eqref{calc:201f} compare the absolute polynomials at the scale
\(-M\), including the scalar when present. Their nonzero
coefficient differences have excesses at least
\begin{equation*}
\fitmath{.987\linewidth}{M-2C,\quad \min(2M-4C-2I,M-C),\quad M-2C,}
\end{equation*}
each strictly above \(B\) since \(M\ge3B,\ B>C+I/2\).
The denominators in \(V\) have a unique dominant monomial.
Consequently the corresponding scalar norm coefficients
of degrees \(j\ge2\) differ by orders \(>jP+B\ge M\),
and the trace changes in order \(>P+B>M/2\).
The chart estimate for the untwisted factor uses
\(v V\ge P\ge B\). This gives \eqref{calc:201f}, and the same
absolute comparison transports \(J_{\rm cub}\) since
\(M-4B+B\ge0\). These estimates likewise apply when
\(D_0>3B\), as \(vV\ge D_0-2B\) in that case.

\proofstep{2}{Scalar transport}\hypertarget{proofstep:4975230}{} 

For \(I<C\) use the full list calculation through \eqref{calc:191h}
as in Proposition~\ref{calcs:D4.18}, with \(u=4C-D_0\le C-I\),
including negative \(u\). The genuine transport unit is
ordinary there by \eqref{calc:199c} with \(C\) in place of \(e\),
or Proposition~\ref{calcs:D4.18} at equality. As in Proposition~\ref{calcs:D4.22}, choose the square
approximation over \(RH\) with gain \(C/2\), using
\(L_D=B-A/2>C/2\) upon tracing. Both supplements at
\(d\) vanish by \(M+B>4F_*\) and
\(M+2B>5C+2I\).

For \(I>C\) use instead the external scalar list and
transfer of \eqref{calc:192b}--\eqref{calc:192c}, with \(I\) as the lower
bound on \(v_F(2)\) as in the source calculation of Proposition~\ref{calc:200}.
Indeed for \(u=2A-D_0>0\) the gap satisfies
\(g=M-D_0>u\) since \(M>2A\).
All source estimates there use only
\(3C+V>2I,\ V=D_0-I-3C\ge0,\ V+u=I-C\),
and the positive-weight version in Proposition~\ref{calcs:D4.20} applies for
\(u<0\). The supplements are one. The norm uses
\(M+B>4F_*\), and \eqref{calc:125c} with precision \(I\)
uses \(M+B>4C+I,\ D_0>4C\).
Here \(A>e\ge B\) by \(D_0<4C+I<5A/2\).
In this range \(M>4C\), so the quadratic norm part of
the displacement in \eqref{calc:202c} is killed. In both orders the
rest of \eqref{calc:202c} and the constant projection use just
\(M\ge3B,\ B>F_*\), all their margins staying strict.
We use the actual square reference at \(q\) as in Proposition~\ref{calcs:D4.22}.

\proofstep{3}{The endpoint at test depth \(3B\)}\hypertarget{proofstep:4976660}{} 

For \(M>3B\) the average, test quotients and compact
differential in Proposition~\ref{calcs:D4.22} are unchanged. In the upper order
the uses of the lower depth \(k=D_0\) are just
\(k>2B\) in \eqref{calc:159c} and \(P>(k-W)/2\) in the second
evaluation. In \eqref{calc:154c} the estimates
\(r+3\delta+\min(A,B)>2B,\ 2r+\delta>t-B\)
use \(t+\min(A,B)>4B\) when \(d_0<0\) in this order.
For \(d_0\ge0\) the estimates of \eqref{calc:181c} only require
\(\delta>0\) there.

If \(M=3B\) then \(q=0,\ M=t>D_0\). Keep the extra
test fourth norm \eqref{calc:193c}. The endpoint calculation of
Proposition~\ref{calcs:D4.7} uses the following inequalities for \(A=I+C\).
\begin{equation*}
\fitmath{.987\linewidth}{A<3B/2,\quad 2Y+I/2=M-F_*>M-B,\quad
                    P_0=B-F_*>d_0=B-A.}
\end{equation*}
If \(d_0\ge0\) then \(A<B\) by parity. The average on
\(v y'\ge P=B\) selects
\(v y\ge\min(X+\delta/2,X+d_0/2)>X\), killing \eqref{calc:193c}.
The norm precision \(P_0\) is sufficient and the five
test bounds after \eqref{calc:193c} use only \(A>0,\ I>0\)
and the odd and second gains \(A,I\). If \(d_0<0\)
then \(A>B\); the formal phase is one on the closed ideal
at \(Y\) since \(2Y+I/2>M-B,\ 2Y>k-A\).
Averaging again selects \(v y>X\). Both test quotients
are one by \eqref{calc:170b} and the scaled differences of \eqref{calc:154c}
have the strict gain \(\delta>0\). The ordinary source
unit here also follows by the just-proved \eqref{calc:201f}.
The inverse-coefficient transport of Proposition~\ref{calcs:D4.22} still works
since \(m=M-2C>B\). This proves \eqref{calc:208a} by signed descent.

\proofstep{4}{The second relative trace change}\hypertarget{proofstep:4978280}{} 

For a strict pair, \eqref{calc:208a} in fact needs only
\begin{equation}\label{calc:208b}
\fitmath{.86\linewidth}{D_0>5e/2,\qquad B>F_* .}
\end{equation}
Suppose \(D_0<3I\), the only additional case by parity.
By \eqref{calc:189f}, \eqref{calc:140b} and the least arithmetic break bound,
\begin{equation*}
\fitmath{.987\linewidth}{I/2<C<2I/3,\quad D_0=I+3C+V,\quad
   0\le V<2I-3C<C,\quad u=2A-D_0=I-C-V>0.}
\end{equation*}
Indeed the arithmetic break exceeds \(i\) by \eqref{calc:134b}, \eqref{calc:140b}
if \(S>3l\), and directly by \(s>5i\) at \(S=3l\).
We have \(3l\le S<4l\), as \(C>I/2\), and
\begin{equation*}
\fitmath{.987\linewidth}{B>I,\qquad A>5e/4>B,\qquad M\ge3B>2A,\qquad
                         g=M-D_0>u.}
\end{equation*}
In the genuine compact quartic the relative polynomial is now
\begin{equation*}
\fitmath{.987\linewidth}{X^2-(p_R+\delta_R+\eta)X+n_R,\quad
        \eta=-N_R d_R(1)\in F,\quad v\eta=-2I .}
\end{equation*}
This uses \eqref{calc:149b} over \(R\) followed by \eqref{calc:141b}, with the
adaptation and scalar moves of \eqref{calc:143a}, the proof of Proposition~\ref{calcs:D3.50}. More precisely
the adaptation in \eqref{calc:140c}, if needed, changes the final
quartic by excess at least
\(\min(m'+2i,2m')>s-2i\) in quartic grades by \eqref{calc:189d},
where \(m'=(s+1)/2-i\). Restore the displayed coefficient
by \eqref{calc:116b}. The ordinary law above grade \(2i\) survives since
the companion change times a grade \(>2i\) increment
has grade \(>s\) before multiplication by the coefficient,
and the higher trace errors of \eqref{calc:116d}--\eqref{calc:116e} vanish as
in \eqref{calc:143f}. The added term
has relative excess \(D_0-2I>C\), so the relative trace
gain is still at least \(C\). In the absolute polynomial
the extra coefficients of degrees three, two, one are
\begin{equation*}
\fitmath{.987\linewidth}{-2\eta,\qquad
       \eta\Tr_R(p_R+\delta_R)+\eta^2,\qquad
                         -\eta\Tr_R n_R .}
\end{equation*}
At scale \(-K\) for \(K\ge D_0\) their excesses are
at least
\begin{equation*}
\fitmath{.987\linewidth}{K-I,\quad \min(2K-4I,K+C-I),\quad K-I.}
\end{equation*}
For \(K=D_0\) these preserve \eqref{calc:192b}, since
\(2C>I,\ V<C\). For \(K=M\) they exceed
\(\max(2B,M/2)\) by \(M\ge3B,\ B>I\).
Thus the displacement and both projections in \eqref{calc:202c}
are unchanged, including the comparison at the scalar
endpoints with the full displaced trace.

For clarity, the external scalar list through the transfer
in \eqref{calc:192a} does not need \(D_0>3I\). We use \(I\) in place
of \(e\) there, \(C\) in place of \(f\), and
\(G=4I,\ w=4A\) in quartic grades. On the two rows
of scalar heights \(h'\) the inequalities are
\begin{equation*}
\fitmath{.987\linewidth}{h'<4C+2V\quad\text{or}\quad h'>2A .}
\end{equation*}
In the lower row the margins of
\(2L-J,4L+w-N,2L+L'+w-N,2L+2L'+G-N\) are
\(2V,4V+2,2V+1,4V+1\), respectively. In the upper
row, with \(z'=h'-I-3C>I-C\), they are
\(2z'-1/2,4z',2z'+1/2,4z'+1\). Here
\(4(I-C)\ge1\). The other inequalities of \eqref{calc:192a} use
\(I>C,\ V<I-C\) and the two strict height bounds.
Here the substitution in the last line of \eqref{calc:131d}
uses \(w\), not \(2G\). Indeed the pure errors have gains
\(2G,G+w\) and the mixed polars have gain \(w\), as in
\eqref{calc:187b}. Thus \(-4h'+2J_{4h'}+w=1\).
Raw duality gives the gain \(\alpha_0=(l+1)/2\) on the
representative. The four norm terms then gain at least
\(4\alpha_0\), since \(G=4I\ge 2\alpha_0\) and
\(w=G+l\ge3\alpha_0\).
The two margins for \eqref{calc:122h} in the lower row exceed
\(2u+1/2,6u+2V+3/2\), and in the upper row are at least
\(1/2,2(I-C)+3/2\), respectively.
Thus the matched scalar endpoints of Proposition~\ref{calc:146h} give the
same formula \eqref{calc:168b} with the new polynomial. Its
displacement has order \(>2I,h'/2\) by \eqref{calc:192b}.
The two transfer margins are precisely those of \eqref{calc:192a},
by \(V+u=I-C\), and the two supplements are one
by \(M+B>4F_*,\ D_0+I>4C+I\).

Finally the compact label at this coefficient is ordinary
on orders \(>I\) by \eqref{calc:142g}--\eqref{calc:143a}, as in \eqref{calc:147a}.
The arithmetic label is ordinary there too, since
\(2I+A>D_0\). Write \(V_D=\alpha z/Q\)
for the compact increment, to distinguish the gap parameter
\(V\). Then \eqref{calc:201f} follows directly at this input.
\(v V_D\ge P\ge B>I\), the scalar trace and second
increment are ordinary by \(P+A>M/2,\ 2P>M/2\),
and all higher terms vanish when \(q\ne0\) since
\(3P>M\) then. The scalar second minors agree through
order \(M\) by the absolute estimates at scale \(-M\)
above and \(2P+B\ge M\). These checks supply all
source inputs of \eqref{calc:208a}, with \(d_0<0\) throughout this case.
The same comparison of averages and test arguments,
including \(M=3B\), proves \eqref{calc:208b} after signed descent.
For later use, in this last case \(D_0<3I\) the bound
\(A>5e/4\) served only to give \(A>B\). In fact
\(2B<D_0<3I<2A\) suffices. The two scalar inputs are
the fixed strict-pair comparison of \eqref{calc:141a}--\eqref{calc:143a}
at \(5i<s<6i\) and its analogue over the odd tame field.
They give the signed endpoints and \eqref{calc:189e}.
Together with the quadratic lift \eqref{calc:182a} this gives
the cubing of the compact reference quotients before
any comparison with a ramified quadratic test.
\end{proof}

\begin{proposition}[Smaller relative gain above the first-break threshold]\label{calcs:D4.31}
In the induced scale, let \(I=i/2\), \(f=l/4\), and
\(B=j/2\), with \(l\) the least arithmetic relative break.
If \(s>10e\) is odd, \(f<I\), and \(D_0=s/4>3I\),
then every scalar translate of the test agrees with sign for
\[
 B\le f+I/2.
\]
This includes equality at the last permutation break
without any additional lower bound on \(D_0\) in terms of
the test break.
\end{proposition}
\begin{proof}
In the induced scale of \eqref{calc:189f}, we first extend
Proposition~\ref{calcs:D4.25} to \(D_0>3I\) under the strict bound
\(B<f+I/2\).

By Proposition~\ref{calcs:D4.16} we may assume \(D_0<4f+I\). Thus
\(I/2<f<I,\ A=I+f,\ V=D_0-I-3f\in[0,f)\),
and \(l<4e\) is odd. Put \(u=2A-D_0\). We have
\(u+V=I-f,\qquad 2f-I>u,\qquad 3u<I,\qquad A>e,\)
the last by \(5e/2<D_0<4f+I<5A/2\).
We use \eqref{calc:137b}, available since \(D_0>3I\), with the
relative trace change of \eqref{calc:149b}. All source
arguments in Proposition~\ref{calc:200} through \eqref{calc:200c} hold with allowance
\(\max(0,u)\). Indeed \(2u<f,\ I-V=f+u>2u\)
and \(3f+V>2I\). These are exactly the estimates
in \eqref{calc:192a}--\eqref{calc:197a} after using \(I\) for the first trace
gain and as a lower bound on \(v2\). The odd-grade
rounding and the external case \(u<0\) are as in Proposition~\ref{calcs:D4.20}.
The upper cutoff \(D_0\le2e+2f\) used there for the
sign of its allowance is unnecessary here.
For \(B\le I\) use Proposition~\ref{calcs:D4.20} through the equal-break row
with this same allowance. The compact unit then uses
\(4B-D_0<I\), and a scalar second minor is killed
by \(M+I>4B\).

\proofstep{1}{The compact unit and the two depth orders}\hypertarget{proofstep:4984954}{} 

Take \(I<B<f+I/2\), keeping \(M,k,t,q,c,d,g,\lambda\)
as in Proposition~\ref{calc:200}. Thus \(M\ge3B,\ M>3I\).
For the compact unit in \eqref{calc:201e} we have
\(\omega=k-2B+2(t-k)_+\ge M-2B\ge B>I .\)
We use \eqref{calc:207a} with an auxiliary real cutoff \(e'\) in
place of \(e\), satisfying
\(I<e'\le B,\qquad 3e'<D_0,\qquad D_0-2e'\le\omega .\)
Take \(e'=B\) if \(D_0>3B\), and otherwise take
\(e'\) sufficiently close to \(D_0/3\) from below.
Every use of \(e\) in \eqref{calc:201a} is a bound on the two
source gains or a lower bound for \(v2\), or the
choice of the two scalar height cutoffs. Those cutoffs
are inequalities on integral heights and require no
rounding. The trace-change excess \(L=D_0-I-2f\)
satisfies \(\min(2L,L+I)\ge2f>B\), so \eqref{calc:201c}
gives the required scalar transport also when \(e'<B\).
Thus \eqref{calc:201e} applies by \(4B-k-4(t-k)_+\le B<A\).
If a scalar dominates then \(M>3B\).

For \(k\le3B\) the test differential is in the upper
order, with \(q=0\). Its proof \eqref{calc:154c}--\eqref{calc:154f} works
unchanged since the odd gain used there is \(B\),
\(r_{154}=t-2B\ge B\) and
\(r_{154}+3(t-k)+B>2B\). In particular both inverse
coefficients in \eqref{calc:170b} still gain \(B+t-k>B\)
in the scaled basis. This includes \(t=3B\).

\proofstep{2}{Error bounds from the larger depth}\hypertarget{proofstep:4986293}{} 

Set \(a=B-I,\ r=I/2+a=2\ell,\ p'=f-r,\ \Gamma=I/2\)
as in \eqref{calc:200d}, and put
\begin{equation*}
\fitmath{.987\linewidth}{\epsilon=u-g=2A-M-\lambda,\quad
 d_*=\epsilon+a,\quad \rho=\epsilon+2a,\quad
 \Delta_0=d_*+\lambda=2A-M+a,\quad U=\max(0,u,\Delta_0).}
\end{equation*}
We have
\begin{equation*}
\fitmath{.987\linewidth}{\Delta_0\le I-f+a,\qquad \Delta_0\le 2f-I-2a=2p',
       \qquad 3\Delta_0<I,\qquad 2\Delta_0<f .}
\end{equation*}
Indeed the second bound uses \(M\ge3B\), and equality
there forces \(M=t=3B>D_0\), making the first strict.
Combining the two gives the other bounds. More explicitly,
\(2\Delta_0<f\) follows from \(3\Delta_0<I\) for
\(f\ge2I/3\) and from \(\Delta_0<2f-I\) otherwise.
Also \(2\Delta_0\le2u+2a<f+u=I-V\), since
\(u\le I-f,\ 2a<2f-I\). Consequently
\begin{equation*}
\fitmath{.987\linewidth}{2U<f,\qquad 2f-I>U,\qquad I-V>2U,\qquad
 \rho+\lambda=\Delta_0+a<\min(r,2f-I).}
\end{equation*}
Thus \eqref{calc:200c} holds with this larger allowance as well.
In \eqref{calc:200e} the two strict polar and residual bounds use
\(f>\rho+\lambda,\ r>\rho+\lambda\).
The other expansion bounds use \(B>\rho,\ 4X>\rho\),
\(\epsilon<I/3\) and \(2f-I>2a\). For the list
use \eqref{calc:195a} by \(B>2\epsilon\), with its trivial
phase at negative \(\epsilon\). These checks give
the same joint integral and list as Proposition~\ref{calc:200}, Proposition~\ref{calcs:D4.25}.

When \(M>3B\), \(d_*<2p'\). The three margins
of \eqref{calc:200f} are strict by
\(I-f+a>d_*/2,\ p'>d_*/2,\ r>d_*\),
and the odd trace in the test of \(\kappa_D\) is
killed by \(2A>3B+\epsilon\). We use precision
\(>2d_*\) for the even displacement and \(>\rho\)
for its odd projection as in Proposition~\ref{calcs:D4.25}, with \eqref{calc:200c}
at allowance \(U\). For \(q\ne0\) the proof of
\eqref{calc:204c}--\eqref{calc:204f} also applies. Its inequalities are
\(\rho<\min(2f-I,r)\),
\(H_0=4B-M-I<a\le e-I\),
\(M>3B,\ A>B\). In particular
\(\min(2I,e)>I+H_0\) in \eqref{calc:204f}.
This completes the strict case.

\proofstep{3}{The endpoint at \(M=t=3B\)}\hypertarget{proofstep:4988341}{} Now suppose \(M=t=3B\). 

Now \(q=0,\ \lambda=0,\ g=M-D_0>0\).
We have \(d_*=2p'>0\), and \(2A=3B+\epsilon\).
Both traces at the equality in \eqref{calc:200f} must be retained.
They cancel in the relative norm of the centre error.

Write \(z_E=\beta+c,\ w=N_{E/D}r_c,\ z_D=\beta+w\),
with \(r_c\in RH\) from \eqref{calc:127d}, and
\(V_0=(M-A-r)/2\).
Put \(x_b=x_*-x_a\), so \(v x_b\ge V_0\)
and \(4V_0=M-B-d_*\).
We use the closed test of \eqref{calc:194g} on
\(v y\ge (M-A)/2-d_*/4\).
The substitution has margin \(I-f+a-d_*/2>0\)
and the trace to \(D\) reaches \eqref{calc:131f} by \(r>d_*\).
The trace norm to \(H\) in \eqref{calc:148h} now contributes
\(G=-d_H(1)r_c\), because \(v T_1(r_c y)\ge0\).
Thus with \(\Delta\) representing the norm at \(z_D\)
as in \eqref{calc:204c},
\begin{equation*}
\fitmath{.987\linewidth}{v(x_b-(\Delta+G)/z_E)>V_0+d_*/4,\qquad
 v(G/z_E)\ge V_0+p'/2 .}
\end{equation*}
Let \(a'\) be the raw coefficient of \(\kappa_D\).
The two norms in \eqref{calc:130b}--\eqref{calc:130c} are \(-a'z_D\)
and \(-\alpha w\) to respective relative precisions
\(\ell,B\). Since \(\ell>d_*/2\), the relative
mixed trace is killed at the required precision.
Also \(z_D^2\) agrees with \(N_{E/D}z_E\) to precision
at least \(\ell\), and \(w=z_D-\beta\) differs
from \(z_D\) relatively by \(g>0\).
As \(v\alpha-v a'=p'=d_*/2\), this proves
\begin{equation}\label{calc:209b}
\fitmath{.86\linewidth}{N_{E/D}x_b\equiv-(a'+\alpha)/z_D
                           \pmod{v>2V_0+d_*/2}.}
\end{equation}
In the test of \eqref{calc:200f} on \(v y\ge(B-\epsilon)/2\),
the trace has order \(\ge2B\), so now
\(v(a'-\alpha-d(\alpha)-\rho_\alpha)>-A-r+d_*/2 .\)
The second and fourth terms are ordinary by
\(I>\epsilon,\ B>2\epsilon\), and the third is
killed. Thus the two copies of \(\alpha\) in \eqref{calc:209b}
cancel through this precision. Taking the quartic norm
as in \eqref{calc:200f}, with \(I>2d_*\), gives
\begin{equation*}
\fitmath{.987\linewidth}{N_{E/F}x_b\equiv
     \frac{\alpha^2 h_2+K\alpha}{P(0)+n^2}
             \pmod{v>8V_0+2d_*},\qquad n=N_Hc .}
\end{equation*}
Indeed the numerator uses \eqref{calc:200c}, \eqref{calc:194c}, and
\(N_D z_D\) agrees with \(P(0)+n^2\) to relative
order \(>2d_*\) by \eqref{calc:127d} and \(I>2d_*\).
Applying \eqref{calc:130b} at one as in \eqref{calc:194g} now gives
\begin{equation*}
\fitmath{.987\linewidth}{\psi_H(-cT_4(x_b))
   =\psi_F\!\left(-\frac{n(\alpha h_2+K)}{P(0)+n^2}\right).}
\end{equation*}
The terms on the right are precisely the even constant
projection and the repeated scalar lines in \eqref{calc:200f}.
The odd constant projection still vanishes by \(B>\rho\).
Thus \eqref{calc:170e} gives the comparison for \(B<f+I/2\),
including the endpoint \(M=3B\).

\proofstep{4}{Equality with the last permutation break}\hypertarget{proofstep:4991068}{} 

We now turn to the case of equality
\begin{equation}\label{calc:210a}
\fitmath{.86\linewidth}{B=f+I/2 .}
\end{equation}
Take \(D_0<4f+I\) as before. Write
\(M=\max(D_0,t,h)\ge3B\) and use the notation of Proposition~\ref{calcs:D4.24}
with \(C=f\), including \(J=RH,\ Y_0=N_{D/R}\beta,\ Q_R=Y_0+q^2+n\). Put \(C_0=N_R\delta_R\).
We have
\begin{equation*}
\fitmath{.987\linewidth}{M-2A\ge B-I>0,\qquad M>4f,\qquad
                \rho=4f+I-M\le B-I .}
\end{equation*}
In particular \(g>u\) for the list at \(d\), and also
for the two scalar endpoints at \(q\) if present.
As in the strict case, we use the external list of
\eqref{calc:192a} and Proposition~\ref{calc:200}.
The cubic on the list is one since \eqref{calc:125c} applies
to precision \(I\) by the same derivative bound,
and its projected term gains \(B>I\) by the trace
on products. This gives \(2v S\ge D_0+I>4f+I\)
for the sum of \eqref{calc:122i}. By \eqref{calc:167c} its norm factor is
\(\psi_H(-N_D d_1\, d^3/P(-d)).\)
It is one if \(M>3B\), since \(v N_D d_1=-4B\).
For the normalized references use \eqref{calc:170a}--\eqref{calc:170e}.

The compact unit and test differential have the same
estimates as in the strict case since \(2f>B\) and \(A>B\).
In particular the additional compact term is
\(\psi_F(-qE_2(V))\) in the notation of \eqref{calc:203d}.
For \(M>3B\) use the entire joint calculation
\eqref{calc:203b}--\eqref{calc:203e}. Its strict bounds require only
\(M>3B,\ B=f+I/2\) and the source refinement on
\(v x\ge (M-A-f)/2\) after the trace to \(D\).
The latter is available by \eqref{calc:192a}, since
\(M>2A,\ M>I+3f\). The square term in \eqref{calc:203d}
vanishes by \(M>4f,\ M+e>4B\).

Indeed for the displacement, through order \(2B\),
\begin{equation*}
\fitmath{.987\linewidth}{\mathcal X_d\equiv d\Tr_R
                         (\delta_R/Q_R)\pmod{v>2B}.}
\end{equation*}
The mixed and even terms have orders at least
\(M-f,2M-4B>2B\), respectively, and the precision
needed above \(m=M-2f\) is \(\rho<f\), as in Proposition~\ref{calcs:D4.24}.
The test and scalar norm evaluations are ordinary
since \(m>M/2\). Thus their linear terms cancel
by \eqref{calc:170e}. The change of \(G\ell\) gives exactly
\(\psi_F(\alpha q\Tr_R(\delta_R/Q_R))\)
under \(\kappa\), since the inverse part gains \(B>\rho\).
Together these terms give \eqref{calc:203d}, with both phases
trivial if \(q=0\).

\proofstep{5}{The endpoint at \(M=t=3B\)}\hypertarget{proofstep:4993564}{} 

Suppose \(M=t=3B>D_0\), so \(q=0\) and \(d=c\).
The bounds \eqref{calc:203b} still hold, with
\(X=B/2,\ p'=f-2\ell\). In the expansion of \eqref{calc:203c}
retain just the fourth test norm. In fact the test
minor at the centre has order \(\ge2X+I/2>B\),
and on the residual ideal
\begin{equation*}
\fitmath{.987\linewidth}{2Y+\Gamma-M/2=(B-I)/2-\ell+\Gamma>0,\qquad
    4Y+B-M=2f-2\ell>0}
\end{equation*}
since \(\Gamma=\min(I/2,2\ell),\ 2\ell\le f<I\).
The source reaches its true expansion by \(M>2A\)
and \(M>I+3f\). The trace-times-minor and denominator
bounds of \eqref{calc:203c} remain strict. There is no ground scalar.
The centre cube has nominal margin \(\ell-(B-I)/2\).
Each occurrence of \(x_\beta\) or \(x_d\) gains
\(p'/2\), and \(2\ell+p'=f>B-I\).
The term with \(x_J\) alone gains \(3(B-I)/2\).
Thus the cube is killed as well. This gives
\(K_E/G_E=\psi_H(-cT_4(x_*)).\)
Only \(x_d\) can contribute at order \(X\). Indeed
\(x_\beta\) gains an extra \((M-D_0)/2\) in \eqref{calc:203b},
and \(x_J\) gains \((B-I)/2\). Write \(a_J\)
as in \eqref{calc:203e}, zero when \(\ell=0\).
If \(2\ell=f\), then
\(N_{E/J}L_d\equiv-a_J c\) to positive relative
precision by \eqref{calc:130b}--\eqref{calc:130c}. As \(z_E/c\) is principal,
this yields
\begin{equation*}
\fitmath{.987\linewidth}{N_{E/F}x_*\equiv N_{J/F}a_J/n^2
                                  \pmod{v>8X}.}
\end{equation*}
If \(2\ell<f\), both sides vanish to this precision,
since \(v a_J\ge-A-2\ell>-2B\).
We use \eqref{calc:203e} with precision parameter zero, possible since
\(B>I\). Its proof on \(0<2\eta<B-I\) is independent
of the depths. Taking the outer norm gives
\(N_{J/F}a_J\equiv C_0(C_0+\alpha^2)\pmod{v>-8B}\)
by the trace gain \(I\). Hence \eqref{calc:130b} at one gives
\begin{equation}\label{calc:210b}
\fitmath{.86\linewidth}{\psi_H(-cT_4(x_*))
      =\psi_F\left(-\frac{C_0^2}{\alpha n}
                    -\frac{\alpha C_0}{n}\right).}
\end{equation}
This includes cancellation of the two signs when the
last quadratic step has smaller break.

The first term is the external list norm at this endpoint.
Indeed \(P(-c)/c^4\) is principal and \(N_Dd_1\)
agrees with \(C_0\) to positive relative precision
by \eqref{calc:200c}. Apply \eqref{calc:130b} at one to
\(\psi_H(-N_Dd_1/c)\). For the second term, the even
displacement now has order \(2B\), and its constant
projection through this order is \(-C_0/n\), by
\(c^2\equiv-n\) to positive relative precision.
The odd term still gains \(B>\rho\) in projection.
Thus the second term is the quadratic character of
the displacement. All arguments in \eqref{calc:210b} have order
zero, so inversion is immaterial. This proves \eqref{calc:210a}
by the same normalized comparison.

\proofstep{6}{Source orders at the last permutation break}\hypertarget{proofstep:4996320}{} 

The proof of \eqref{calc:210a}--\eqref{calc:210b} extends to every strict pair at
odd \(s>10e\) with \(B=C+I/2\), using \(C=l/4\)
for the least arithmetic relative break. As before take
\(D_0<4C+I\) by Proposition~\ref{calcs:D4.16}. In all cases
\(B>I,\ A>B,\ M\ge3B>2A\).

When \(D_0<3I\), use both relative trace changes in the genuine
polynomial and the scalar transfer of \eqref{calc:208b}. All shifts
are external because \(g>u\) where \(u=2A-D_0\).
The cubic is still one by \(D_0>4C\) and the
precision \(I\) in \eqref{calc:125c}. Keep the norm at equality
as in \eqref{calc:210b}. There
\(N_Dd_1\equiv C_0=N_R\delta_R\) to positive relative
precision by \eqref{calc:166e}, since \(2C>I\). The extra trace
change \(\eta\) of \eqref{calc:208b} remains invisible in the
displacement and the constant projection, by the
same excess bounds at scale \(-M\), using \(B>I\).
In \eqref{calc:201e} use the compact law above order \(I\)
and the absolute minor comparison of \eqref{calc:208b}, since
\(M-2B\ge B>I\). The joint calculation of \eqref{calc:203b}
uses the source trace only in the group of \eqref{calc:192a},
available by \(M>I+3C,\ M>2A\).
This proves the extension in this order.

For \(I<C\) use \eqref{calc:191h} by Proposition~\ref{calcs:D4.18}.
In \eqref{calc:191d} take \(r_d\in J\) as at the end of Proposition~\ref{calcs:D4.24},
using the trace gain \(C\) after replacing
\(z_E^2\) by \(-Y_0+d^2\). Its cubic is one since
\(M+2C>4C+I\). The norm is again retained at
\(M=3B\), with \(N_D d_1\equiv C_0\) to positive
relative order by \eqref{calc:191b}.
The compact unit uses \eqref{calc:207a}, \eqref{calc:201e}, as
\(\min(2L,L+I)\ge\min(2C,A)>B\) for \(L=D_0-I-2C\).
The test differential uses \(A>B\) and the same
upper-order argument as in Proposition~\ref{calcs:D4.28}.
For \(M>3B\), apply \eqref{calc:203b}--\eqref{calc:203e} and the last
paragraph of Proposition~\ref{calcs:D4.24}. In particular when \(M\le4C\)
retain the norm of the odd displacement. Its square
is valid since \(I+\rho<B\) for \(\rho=4C+I-M\).
The comparison also holds at the zero test input.

At \(M=t=3B\) there is no scalar. In both orders
of \(I,C\), \eqref{calc:210b} still uses
\((B-I)/2-\ell+\min(I/2,2\ell)>0\)
since \(2\ell\le C\), with lower bound \(I/4\)
on the branch where the minimum is \(I/2\).
All other endpoint estimates there use
\(B>I,\ A>B,\ 2C>I\). The test displacement is
ordinary by \(M-2C>B=(M-B)/2\), even if it has
order at most \(M/2\). Its odd part vanishes on
constant projection by the gain \(B\), and its even
part gives the same sign as in \eqref{calc:210b}. This proves
the asserted equality case after signed descent.

\proofstep{7}{Joint localization at the last permutation break}\hypertarget{proofstep:4998985}{} We verify the equality calculations in Proposition~\ref{calcs:D4.24} and \eqref{calc:210a}. 

We use \(C=l/4,\ B=C+I/2>I,\ A=I+C\) and \(0\le2\ell\le C\), including \(\ell=0\). This verifies the joint integral with the two stationary sets of \eqref{calc:126c}, \eqref{calc:148a}, the formal reference and the indicated source prescription as inputs.

At \(M\ge3B\), \(Y-X=(C-\ell)/2>0\) and \(2Y+\Gamma-M/2\ge(B-I)/2-\ell+\min(I/2,2\ell)>0\). On the branch \(2\ell\ge I/2\) the latter is at least \(I/4\), on the other it is at least \((B-I)/2\). On the open ideal \(v y>Y\), \(2vT_1(y)>M+W-2B\) and \(2v\Tr_{E/J}y>M-A+\ell\). These strict bounds justify the first and fourth norm representatives. For the middle two at \(\ell=0\) the norm terms themselves are invisible, including on the product algebra; use zero representatives. The gains in \eqref{calc:203b} now give the centre minor order \(2X+I/2\) or better since \(p'+\Gamma\ge I/2\). The cube starts with margin \(\ell-\rho/2\). One middle factor suffices by \(2\ell+p'=C\), and a factor from \(x_J\) suffices for \(M>3B\) by \(B-I>\rho\). The pure \(x_q\) term has the extra product trace gain. At \(M=3B\) one has \(q=0\), so a term containing only \(x_J\) gains \(3(B-I)/2\). The test fourth norm is then the sole additional term and is constant on translates of order \(>X\).

For \eqref{calc:203e} choose \(\rho<2\eta<B-I\) if \(\rho\ge0\), using precision zero instead of \(\rho\) for \eqref{calc:210b}. The character on \(R\) is the product, so the ordinary coefficient on \(v>B\) is \(\delta=\alpha+\delta_R\) even if this sum loses its first digit. On the test ideal \(v>C-\eta\) both the trace and norm have order \(>B\). In taking the next norm, the two errors have gains \(2\eta\) and \(C+\eta\), and the cross term of the main summands gains \(C\). This proves the additive precision of \eqref{calc:203e} without division by \(\delta\). In particular the two products on the right vanish to the prescribed precision when the step is split. For the polar terms the corrected gain for a middle factor is \((C+I)/2\); for \(x_J\) it is \(B/2+\ell\). Both suffice since \(I+\rho<B\). The replacement by squares uses \(e\ge B\) and the conjugation gain \(B\) on \(H\), and the remaining norm error is killed by
\(2p'+\min(\Gamma+2\ell,W-B+\ell)\ge B.\)
Expanding \(\alpha\delta Y_0+\delta_R\delta(q^2+n)+\alpha^2 q^2\) gives the three terms of \eqref{calc:203d}, up to even multiples invisible in this precision.

At \(M=t=3B\), \(x_\beta\) gains \((M-D_0)/2>0\), so only \(x_d\) can contribute at order \(X\). The leading norm formula and \eqref{calc:203e} at precision zero give \(N_{E/F}x_*\equiv C_0(C_0+\alpha^2)/n^2\) modulo orders \(>8X\). For \(z=-cT_4(x_*)\) the normalized \(H\)-order is at least \(-B\). Divide by the coefficient \(d_H(1)\) of \eqref{calc:130b} of order \(-B\) in ground units and apply its norm identity. The quotient is integral and \(-N_H d_H(1)\) can be replaced by \(\alpha\) in the terminal residue. This gives both terms of \eqref{calc:210b}, even if they cancel. They are the list norm and the even constant projection respectively. This computation needs no strict inequality between \(I\) and \(C\).
\end{proof}

\begin{proposition}[Strict pairs below the first-break threshold]\label{calcs:D4.32}
We use the least arithmetic relative break \(l=4C\) and the
two genuine trace changes of \eqref{calc:208b}. At odd
\(s>10e\), the signed comparison and all scalar translates
hold when
\[
 D_0=s/4<3I,\qquad I<B<C+I/2.
\]
\end{proposition}
\begin{proof}
We adapt the strict case of Proposition~\ref{calcs:D4.31} to \(D_0<3I\).
Here \(I/2<C<2I/3\), \(A=I+C>e\), and
\begin{equation*}
\fitmath{.987\linewidth}{D_0=I+3C+V,\quad 0\le V<2I-3C,\quad
            u=2A-D_0=I-C-V>2C-I .}
\end{equation*}
The external scalar lines of gap \(>u\) have already been
verified in \eqref{calc:208b}, as have the coefficient bounds of \eqref{calc:192b}.
For the compact unit use the last paragraph of \eqref{calc:208b} since
\(vV_D\ge M-2B\ge B>I\), and both labels are ordinary
above \(I\). At scale \(-M\) the nonzero changes of the
absolute polynomial have excesses at least
\begin{equation*}
\fitmath{.987\linewidth}{M-2C,\quad \min(2M-4C-2I,M-C),\quad M-2C ,}
\end{equation*}
all strictly above \(B\). Indeed \(M\ge3B,\ C<2I/3<B\).
This proves \eqref{calc:201e}, including the second minor for
a dominating scalar. The test step is unchanged from
Proposition~\ref{calcs:D4.31} since \(A>B\) and \(D_0<3B\). In particular if
\(q=0\) the order is upper.

\proofstep{1}{Precision on the repeated lines}\hypertarget{proofstep:5003797}{} 

Keep the notation of Proposition~\ref{calcs:D4.31} with \(f=C\). Now
\begin{equation*}
\fitmath{.987\linewidth}{\lambda=0,\quad g=M-D_0>0,\quad
 a=B-I>0,\quad r=I/2+a,\quad p'=C-r>0,\quad
 \epsilon=u-g=2A-M,\quad d_*=\epsilon+a,\quad
 \rho=\epsilon+2a .}
\end{equation*}
We use allowance \(U=\max(0,d_*)\), with no \(u\) in
this maximum. In fact
\begin{equation*}
\fitmath{.987\linewidth}{d_*\le2p'=2C-I-2a,\qquad
 \rho\le2C-I-a,\qquad
 2C-I<\min(C/2,I/3),\qquad I-V=C+u>2U.}
\end{equation*}
Here \(2d_*\le4p'\) is strict unless \(M=t=3B\).
In particular \(\rho<\min(2C-I,r)\).
Thus \eqref{calc:194c} and \eqref{calc:194d} apply at allowance \(U\).
For \eqref{calc:194d} with the new polynomial, the added degree-two
coefficient has relative gain above \(N_R\delta_R\)
at least
\(\min(4C-2I,\ 2C-V)>2U\)
by the bound on \(\eta\Tr_R(p_R+\delta_R)+\eta^2\)
in \eqref{calc:208b}. Consequently \eqref{calc:200c} still holds. The whole added
polynomial at the test has relative weight \(>2B,M/2\)
by \eqref{calc:208b}, so it does not affect the constant projection.

If \(\epsilon<0\) the list uses only the external lines.
Suppose \(\epsilon\ge0\). We use \eqref{calc:195a} through weight
\(2u<I\), still below \(v_F(2)\) and below the gain of
every nonconstant coefficient of the quartic apart from
the leading one. In fact \(2C+2V>I\) in \eqref{calc:192b}.
The linear term is above the cutoff by \(B>I\).
Thus the same even calculation gives \eqref{calc:195a} with \(n_d\)
and precision \(>2\epsilon\), and the derivative transfer
there uses \(V+u=I-C\) as before. This is the only use of
the full cutoff \(2u\).

Every repeated line in this list has gap \(g'\ge g\).
Its local parameter \(\epsilon'=u-g'\) satisfies
\(0\le\epsilon'\le\epsilon\le U\).
Thus all adjoints and norm comparisons on these lines
use the smaller allowance just proved. For clarity, in
\eqref{calc:194f}, Proposition~\ref{calcs:D4.11} the strict bounds are
\begin{equation*}
\fitmath{.987\linewidth}{\begin{gathered}
  2(Y_--X_0)= C-\lambda'-\epsilon'/2>0,\qquad
  3Y_-+A-M'=(M'-A)/2-3\epsilon'/4>0,\\
  5X_0+A-h'=3I/2-C-3\epsilon'/2+2\lambda'>0,
     \qquad 6X_0+I-h'=2(V+g'+\lambda')>0 .
 \end{gathered}}
\end{equation*}
Here \(\lambda'+\epsilon'\le u<C\), and
\(3\epsilon'<I\). The ordinary ratio of fourth norms
uses \(2I-\epsilon'>h'/2\) and \(I+8X_0>h'\).
These follow from \(h'=2A-\epsilon'-2\lambda'\),
\(I-C>\epsilon'\) and \(3\epsilon'<I\).
The error in replacing \(N_Dd_1\) by \(h_2\) therefore
has the required precision even for the first line of
gap \(g\). This proves the same squared endpoint values
as Proposition~\ref{calcs:D4.11}, with only the additional phase
\(\psi_F(K\mathcal V(n_d))\). At \(q\ne0\) use the
two genuine scalar endpoints in the divisor of \eqref{calc:170a}.

\proofstep{2}{Joint comparison with the fourth norm retained}\hypertarget{proofstep:5006587}{} 

The estimates of \eqref{calc:200e} now apply with \(M>3I\) even
though the original depth was smaller. In fact
\(X=(I-\epsilon)/2=(C+V+g)/2\) reaches the source
grade \(L_s\) by rounding, and \(2X-(M-A)/2=(V+g)/2>0\).
The centre, cubic, residual and polar margins of Proposition~\ref{calcs:D4.31}
use exactly \(2p'>0,\ \rho<\min(r,C),\ B>\rho\),
\(3\epsilon<I\) and \(V+g>0\). For the cubic projection
use \(D_0+I>4C+I\), since \(I>C\).
The numerator and denominator precisions of \eqref{calc:200f}
require \(2d_*<I,\ \rho<I\), both strict.
Consequently for \(M>3B\) the pure fourth term follows
from \(d_*<2p'\) as in Proposition~\ref{calcs:D4.31}. With a dominating scalar,
\eqref{calc:204c}--\eqref{calc:204f} need \(\rho<\min(2C-I,r)\) and
\(4B-M-I<a\le e-I\), so the odd projection and compact
minor agree as well.

At \(M=t=3B\), one has \(q=0\), \(d_*=2p'\) and
\(2A=3B+\epsilon\). We apply the two surviving trace
calculation \eqref{calc:209b} since both uses of \(g>0\) are strict and
\(\ell=r/2>d_*/2\). The two copies of \(\alpha\) again
cancel, and \eqref{calc:200c} at allowance \(U=d_*\) gives the
required last phase. The same signed descent gives the comparison.
\end{proof}

\subsection{Fourth norms and displaced equal increments}

\begin{lemma}[A common fourth-norm calculation across the threshold]\label{calcs:D4.33}
Let \(I/2<f<I\) and \(I<B<f+I/2\), with least
arithmetic relative break \(4f\). Using the genuine scalar
endpoints and polynomial of \eqref{calc:137b} above
\(D_0=3I\), or of \eqref{calc:208b} below it, the joint
fourth-norm calculation gives the same signed phase comparison
in Propositions~\ref{calcs:D4.31} and~\ref{calcs:D4.32}.
This assertion assumes the polynomial, type, and reference
identities used there and requires no additional inequality
\(2p'>u\).
\end{lemma}
\begin{proof}
\proofstep{1}{Fourth norm bounds across \(D_0=3I\)}\hypertarget{proofstep:5008371}{}

Use the notation of Proposition~\ref{calcs:D4.31} and put \(k_d=M-\lambda\).
On the two sides of \(D_0=3I\), only the numerical estimates
for the list differ.

Put \(a=B-I,\ r=I/2+a,\ p'=f-r,\ \ell=r/2\), so \(\Gamma=I/2,\ A+r-2B=p'\). For \(\epsilon=2A-M-\lambda,\ d_*=\epsilon+a,\ \rho=d_*+a\) one has
\begin{equation*}
\fitmath{.987\linewidth}{d_*+\lambda\le2p',\qquad
 2p'-d_* =M+\lambda-3B,\qquad
 \rho+\lambda\le2f-I-a<2f-I .}
\end{equation*}
For \(D_0>3I\), combine the first bound with \(d_*+\lambda\le I-f+a\). They cannot both be equalities since \(D_0\ne3B\). This gives \(3(d_*+\lambda)<I\) and \(2(d_*+\lambda)<f\), using \(2f-I\le f/2\) when \(f\le2I/3\). For \(D_0<3I\) one has \(\lambda=0,\ f<2I/3\), so the same conclusions follow at once. In particular \(\rho+\lambda<r\). In \eqref{calc:200e} use \(f>\rho+\lambda,\ r>\rho+\lambda\) for the polar and residual bounds, and \(2p'>\epsilon\) for the ordinary quotient at \(q\ne0\). There is no need for \(2p'>u\), which does not follow in this generality. The fourth norm remaining on the residual lattice has positive margin \(I/2-\epsilon\). In the mixed norm comparisons the gain \(p'+\Gamma\) exceeds the requirement \(2f-B+\epsilon\) by \(V+g>0\), and \(W-B\) is larger still. The cubic margin is \((V+\sigma)/2\), with the strict centre improvement if \(V=\sigma=0\) since \(\lambda>0\). For compact transport at \(D_0>3I\) the real cutoff in Proposition~\ref{calcs:D4.31} exists since \(M-2B\ge B\) and \((D_0-B)/2<D_0/3\) when \(D_0<3B\). At \(D_0<3I\) use the ordinary law above \(I\) at the twice changed coefficient. In both cases the extra test comparison only requires \(A>B\) and the scaled inverse gain \(B+|t-k|\).

For the scalar list when \(D_0<3I\) the derivative proof after \eqref{calc:197a} still works. If \(\epsilon\ge0\), make the list to weight \(2u<I\) but use the fourth adjoints at allowance \(U=d_*\), which is smaller than \(2f-I\) and satisfies \(2U<f\). Every line has \(g_i\ge g\). At the two tests in \eqref{calc:196g} the fourfold orders are at least \(h_i-u-\epsilon+g_i\ge h_i-2\epsilon\), so no adjoint at allowance \(u\) is needed. The same is true for the polar conversion, whose arguments have order \(\ge-A-\epsilon/2\). The two sums still give zero under the indicated pairings since \(B>2\epsilon\). For the combined coefficient \(\mathcal H-N_D(d_1)X^2\) use excess at least \(\min(A+V,2f+2V+2\epsilon)\) with strictness on the second bound by \eqref{calc:200c} and the extra coefficient estimate of Proposition~\ref{calcs:D4.32}. After adding \(2f+2V+g-D_0\) the margins are \(2V+g,\ 2V+\epsilon\) respectively. This also covers \(V=\epsilon=0\). For the scalar centre estimates use the inequalities of Proposition~\ref{calcs:D4.32}, with the ordinary ratio denominator margin \(2(V+g_i+\lambda_i)>0\). For \(\epsilon<0\) use the exterior list of \eqref{calc:208b}. Thus the same unsquared calculation suffices.

\proofstep{2}{Retaining the trace term away from equality}\hypertarget{proofstep:5011520}{}  If \(d_*<0\) the pure fourth correction, the even projection and the list phase vanish. Otherwise put \(V_0=(M-A-r)/2,\ z_D=\beta+N_{E/D}r_d,\ z_E=\beta+d,\ x_b=x_*-x_a\). Thus \(4V_0=k_d-B-d_*\). Test \eqref{calc:127b} on the closed ideal of order at least \((M-A)/2-d_*/4\). The replacement and trace margins are \(I-f+a-d_*/2>0,\ r>d_*\). With \(\Delta\) the relative norm representative of \eqref{calc:204c}, retain the two trace representatives \(G=d_H(q)-d_H(1)r_d\), omitting the first at \(q=0\). Their arguments have orders at least \(M/2+(2p'-d_*)/4\) and \((2p'-d_*)/4\). By closed-ideal duality
\begin{equation*}
\fitmath{.987\linewidth}{v(x_b-(\Delta+G)/z_E)>V_0+d_*/4,\qquad
 v(G/z_E)\ge V_0+p'/2 .}
\end{equation*}
In the relative norm the mixed term gains at least \(\ell>d_*/2\) since \(r>d_*\). The pure \(G\) term is negligible if \(2p'>d_*\). At equality necessarily \(M=t=3B>D_0,\ q=0\), and its numerator is \(-\alpha N_{E/D}r_d\) through the required precision by \eqref{calc:130c}. Here \(N_{E/D}r_d/z_D\equiv1\) to positive relative order. Since \(v\alpha-v a'=p'\), both cases give the same congruence \eqref{calc:209b} with \(d\) in place of \(c\). In fact \(z_D^2\) and \(N_{E/D}z_E\) agree relatively to order at least \(I\) by \eqref{calc:127d} and the two quadratic traces.

On \(v y\ge(B-\epsilon)/2\) the first norm increment has order at least \(2B+(M+\lambda-3B)/2\). Retain \(\alpha\) in its ordinary law throughout. This gives \(v(a'-\alpha-d(\alpha)-\rho_\alpha)>-A-r+d_*/2\). The two occurrences of \(\alpha\) therefore cancel in \eqref{calc:209b}, since \(v_F(2)>d_*/2\). By \(I>2d_*\) the quartic norm raises the relative precision to \(>2d_*\), and its mixed terms are invisible. Consequently
\begin{equation*}
\fitmath{.987\linewidth}{N_{E/F}x_b\equiv
 \frac{\alpha^2 h_2+K\alpha}{P_0+n_d^2}
                    \pmod{v>8V_0+2d_*}.}
\end{equation*}
Here \eqref{calc:200c} is used at allowance at least \(d_*\). It is enough to apply \eqref{calc:130b} at one, since \(2d_*<B\). This gives the phase at \(-n_d(\alpha h_2+K)/(P_0+n_d^2)\), accounting for the even projection and the list simultaneously. No argument by continuity at \(M=3B\) is needed.

\proofstep{3}{Odd projection with a dominating scalar}\hypertarget{proofstep:5013777}{} For a dominating scalar, we evaluate the odd projection as follows.  For \(\rho\ge0\) use \eqref{calc:204c} at precision \(\rho\), independently of the sign of \(d_*\). Here \(H_0=\rho-2p'<a\) and the trace representatives have second minor of order \(\ge M-2B+I>M/2\), even though their omission from the linear representative need not be valid. At the test of \eqref{calc:204d} the norm replacement has margin \((I-\rho)/2>0\). For \(j_0\ge0\), \(2j_0=H_0-2p'<r\) gives the closed test on \(b\) there. Its dual gives an error of order \(>j_0/2\) on \(S\), hence strictly positive norm error by the gain \(B\) on the polar. This yields the subtraction of \(\alpha\) in \eqref{calc:204d}. The two phases are now \eqref{calc:204e} by \(2f-I>\rho,\ f>\rho\), and \eqref{calc:204f} by \(M>3B,\ A>B,\ \min(2I,v_F(2))>I+H_0\) and \(f>H_0\). In particular the last calculation does not require \(M>3e\). The precision for the odd projection comes from \(B,I>\rho\), separately from the even comparison through \(2d_*\). At \(\rho<0\) the compact deficit \(H_0\) is negative too. These checks complete the joint phase comparison subject to the stated polynomial, type and reference identities.
\end{proof}

\begin{proposition}[Displaced equal increments above the scalar threshold]\label{calcs:D4.34}
Suppose \(10e<s<2w\) is odd in the equal-increment family,
and put \(I=w/6\), \(D_0=s/4\). In the induced scale and
after the scalar moves, let \(M\) be the maximum of the
source, test, and dominating scalar depths. The signed
comparison holds whenever
\begin{equation}\label{calc:212a}
\fitmath{.86\linewidth}{M\ge3I .}
\end{equation}
In particular it holds for every test with \(B=j/2\ge I\).
Equality \(M=3I\) is the scalar-free test endpoint \(t=3I\).
\end{proposition}
\begin{proof}
Write \(a=w/3=2I\), \(A=3I/2\), and \(u=3I-D_0\),
so \(0<u<I/2\). We use the quartics of \eqref{calc:144a}--\eqref{calc:146a} and
the two towers from \eqref{calc:189f}, making the scalar moves of \eqref{calc:149a}.
Put \(t=b/2\ge3B\), \(k=\max(D_0,h)\), and \(M=\max(k,t)\),
with \(q=0\) or \(h=-v q>\max(D_0,t)\).
In this scale the two steps of the quartic tower have
break \(2I=a\), an odd integer. Hence equality in \eqref{calc:212a}
means \(t=3I,\ q=0\).

\proofstep{1}{Direct evaluation of the source correction}\hypertarget{proofstep:5016176}{} 

Write \(D_2,D_4,C_2,C_4,\mathcal R\) as in \eqref{calc:144a}, and
\(P_*=P+C_2 X^2-C_4 X\). All orders now use \(v=v_F\).
Set \(d=q+c,\ n_d=N_Hd,\ Q(X)=N_H(X+d)\), and
\(g=M-D_0\ge u\). We have
\begin{equation}\label{calc:212b}
\fitmath{.86\linewidth}{\mathcal R(Q(\beta))=\psi_F(-C_4/n_d).}
\end{equation}
This phase is one for \(g>u\).

We prove the calculation for both depth orders, including the
central range used below. For this calculation only, take
\(k_d=-v d,\ M=\max(D_0,k_d),\ g=|D_0-k_d|>0\),
\(\epsilon=u-g\), and assume \(B>\epsilon\).
Write \(P_0=P(0),\ p_d=\Tr_H d,\ J_d=P_0+n_d^2\).
We claim
\[
 \mathcal R(Q(\beta))=\psi_F(-C_4 m),\qquad m=n_d/J_d.
\]
Here \(v m=4M-2k_d=6I-2\epsilon\). If \(M\ge3I\), then
\(M=k_d,\ \epsilon\le0\), and \(m\) agrees with \(1/n_d\)
modulo orders \(>6I\), giving \eqref{calc:212b}.

Use a signed list as in \eqref{calc:144j} representing the
full value \(Q(\beta)\) to relative order at least \(I\).
Write \(e_j=e_j(T)\) and let \(p_j\) denote the power sums
there. By the division argument of \eqref{calc:145c}, expansion
of \(Q(\beta(1+Z))/Q(\beta)\) gives, modulo orders \(\ge I\),
\[
 e_1\equiv\frac{2\beta^2+p_d\beta}{Q(\beta)},\qquad
 e_2\equiv\frac{\beta^2}{Q(\beta)},\qquad e_3\equiv0.
\]
In particular \(v e_1>u\) by \(v p_d\ge-k_d+B\) and
\(g+B>u\). The second coefficient may be a unit.
Newton's identities give \(v p_j>u\) for \(1\le j\le4\),
and \(v p_4,v p_6>2u\) by squaring \(p_2,p_3\)
modulo orders \(\ge I>2u\).
Thus the fourth-power bounds of \eqref{calc:144k} give
\[
 v B_\Sigma>(3D_0+u)/4-A=(D_0-A)/2,\qquad
 v Y_\Sigma>(D_0+u)/4-A=-A/2.
\]
The summed cubic has order \(>-3I+(D_0+u)/2=-A\)
by the squared identity after \eqref{calc:144l}. Hence in
\eqref{calc:144n} only the phase of
\(-D_4^2 W\), \(W=\beta e_2(U_i)+e_2(V_i)\), remains.

In the identity preceding \eqref{calc:144l} keep the product
\(e_1e_2\). Through order \(2u\) it yields
\[
 \beta^2 W^4\equiv e_2(1+e_1+e_2)
       \equiv \frac{\beta^2 n_d}{Q(\beta)^2}
       \equiv \beta^2 m .
\]
Indeed \(Q(\beta)^2\) agrees with \(J_d\) to relative order
\(>2u\), by the gain \(I\) in replacing \(\beta^4\) by
\(P_0\), the factor 2 in the cross terms, and
\(2(g+B)>2u\) for the squared trace term. We obtain
\(v(W^4-m)>2D_0+2u=6I\). By \eqref{calc:144c},
\(v(W-b_m)>3I/2\), since \(v b_m=3I/2-\epsilon/2\)
and \(4v W\ge6I-2\max(\epsilon,0)\). Thus the mixed
fourth powers have order \(>6I\) by \(e>2u\).
Now \(v(D_4 b_m)\ge-\epsilon/2>-I/4\), so \eqref{calc:144b}
gives
\[
 \psi_D(-D_4^2 W)=\psi_D(-D_4^2 b_m)=\psi_F(-C_4 m).
\]
The calculation applies also to the squared reference
\(d=q\) when \(q\ne0\), since then \(p_d=2q\).

We use the normalized expressions of \eqref{calc:170a}--\eqref{calc:170d} with the
two quartics. No list transfer error occurs here.
Power-basis transport in \eqref{calc:144a} identifies \(Q(\beta)\)
with \(Q(\gamma)\) and the normalized divisors exactly
through the label cutoff, with ratio \(r_0\mathcal R\).
The inverse-coefficient estimate of \eqref{calc:170b} uses \(A>B\),
since \(B\le e<6I/5\). For \(t<4B\) the compact differential
of \eqref{calc:154a} applies since \(M+A>4B\), also at \(M=3B\)
in upper order by the strict gap as in \eqref{calc:193c}.
The unit \(V_*=\alpha z_*/(z_*^2+pz_*+n)\) has order
\(P_0+(M-k)\), where \(P_0=M-2B\), hence strictly above
\(I\). Indeed \(M\ge3B,\ M\ge3I\) and equality in both
forces \(k<M\). Thus the untwisted label is ordinary
by \eqref{calc:145a}. For a dominating scalar the trace and second
minor are ordinary and the higher ones killed by
\(P_0>B,\ 3P_0>M\). The only possible supplementary
compact factor is \(\psi_F(-q E_2(V))\), with
\(V=\alpha z/(z^2+pz+n)\) at the arithmetic coefficient,
as in \eqref{calc:201e}. For this replacement the companion
coefficients agree to excess at least \(2D_0-4I>I\),
whereas the required gain is at most \(4B-M\le B\),
strictly below \(2D_0-4I\) by \(D_0>5e/2,\ e>I\).
This factor is one unless \(B>I\). For \(t>4B\)
the common test coefficient needs no differential,
and this factor is already one.

Set \(X_d=(C_2d^2+C_4d)/P(-d)\). Its order is
\(\ge2M-4I>M/2\). Thus the test and scalar
pullbacks of its unit give precisely
\(\psi_H(-d X_d)\) in the inverse label, with the
same convention for the two reference arguments.
Here \(v(C_4d^2/P(-d))\ge2M-6I\ge0\), so this
factor is
\begin{equation}\label{calc:212c}
\fitmath{.86\linewidth}{\psi_H(-C_2d^3/P(-d)).}
\end{equation}
The constant projection of \eqref{calc:170b} is unchanged for
\(M>3I\) or \(B<I\), since \(2M-4I>2B\).
At \(M=3I,\ B=I\) it gives the additional sign
\(\psi_F(\alpha C_2/n_d)\), since \(d=c,\ c^2\equiv-n_d\)
relatively to order \(B\) and \(P(-c)/c^4\) is principal.
Consequently after the formal Gaussian identity the
required joint factors are \eqref{calc:212b}, \eqref{calc:212c}, this last sign
at equality, and the compact scalar factor above, divided
by the corresponding reference.

\proofstep{2}{Comparison for \(M>3I\)}\hypertarget{proofstep:5020053}{} 

For \(B>I\) we give the average directly, also for use
at \(D_0=5I/2\). Put \(z=\beta+q,\ z_E=z+c\),
\(T=\Tr_{E/D},\ N=N_{E/D}\), and
\[
 X=M/2-B,\quad Y=(M-A)/2,\quad P'=2X,\quad
 L_D=B-A/2,\quad W=B+A/2 .
\]
Here \(M\ge3B>D_0,\ I<B<A\), so \(X<Y<P'\).
On \(v y\ge X\), \(vTy\ge Y>(D_0-A)/2\) and
\(vT_1(y)\ge X+A/2>(M-B)/2\) by \eqref{calc:155c}.
Thus the three traces are ordinary and the same
trace-square identity as in \eqref{calc:157e} gives
\[
 \Psi(y)=\psi_D(-zNy)\,
   \psi_F(-q E_2(Ty))\,\psi_H(-cT_2(y)),
\]
by \eqref{calc:148h}. Here \(E_2=e_{2,D/F}\).
For \(\mathcal A(y)=\psi_E(z_E y)/\Phi(1+y)\) expand
the scalar norm at \(1+Ty+Ny\).
The trace and second minor are ordinary by \(Y+A,2Y+I>M/2\),
the higher terms vanish by \(3Y+A,4Y>M\), and the polar
of the second minor vanishes by \(Y+P'+A>M\).
On the test side \(vT_2(y)\ge P'+I/2>(M-B)/2\),
\(3X+W>M\) and \(4X+B\ge M\). Hence
\[
 \mathcal A(y)/\Psi(y)=
 \psi_F(-q E_2(Ny))\,\psi_H(-cT_4(y)).
\]
Both \(\mathcal A\) and \(\Psi\) are one on \(v y>Y\)
by \(2Y+I/2+B>M\) and \(2L_D+I>A\).
The translations of \eqref{calc:148a}
therefore select \(v y\ge X\), since \(X+Y=M-W\).
When \(M=3B\), \(q=0\) and \(2Y+A>D_0\), so the formal
phase is one even on \(v y\ge Y\). The ratio is invariant
under this ideal since \(Y>X\). Closed averaging selects
\(v y>X\), killing the fourth term of \eqref{calc:193c}.

For \(M>3B\) only the scalar term can remain. Suppose
\(q\ne0\), and put \(D_1=\max(0,(4B-M-I)/2)<B-I<L_D\).
The ratio is invariant modulo \(v y>X+D_1/2\), since a
change there alters \(Ny\) by order \(>P'+D_1\) and
\(2P'+2D_1+I\ge M,\ 2P'+A>M\).
Average the formal phase on \(v y'\ge Y-D_1/2\), inside
that precision. Its test and scalar second minors vanish
with margins at least \(B-I-D_1,\ 2(B-I)-D_1\), respectively.
Thus only \(\psi_D(-zNy')\) remains. In the proof of
\eqref{calc:159c} take the coefficient \(z\) of depth \(M\)
in place of \(\beta\). Indeed \(4M-w>4j-w\), since \(j=2B\)
and \(M>3B\). Thus \eqref{calc:130b} applies to the normalized
coefficient of height \(4M-w\), and the replacement of the
quadratic norm coefficient by \(\alpha\) has the same gain
\(B-I\), independent of \(z\). We obtain
\[
 \psi_D(-zNy')=\psi_E(-Ly'),\qquad
 vL=-M/2-B,\qquad NL=-\alpha z(1+O(B-I)),
\]
since \(Y-D_1/2>(M-W)/2\).
This selects \(y=L/z_E\) modulo orders \(>X+D_1/2\).
Now \(Nz_E=z^2+pz+n\) and \(v(L/z_E)=X\).
Hence \(Ny\equiv -V\) modulo orders \(>P'+D_1\).
Hence the joint factor is \(\psi_F(-q E_2(V))\), also
at the reference. Both \eqref{calc:212b} and \eqref{calc:212c}
are one for \(B>I\).

For \(B\le I,\ M>3I\) use \eqref{calc:157c}--\eqref{calc:157h} with \(D_2\)
of \eqref{calc:144b} as \(d_1\). On \(v x\ge X=M/2-I\)
the source trace reaches the refinement group
\(v\ge D_0/2-I\) in \eqref{calc:144e}, and \(3X+A>M\).
The second and higher source increments are ordinary
by \(2X>(M-A)/2\). These replace the only uses of
the undisplaced source cutoff. Thus the only joint factor
is exactly \eqref{calc:212c} by \eqref{calc:157a}, and the two sides agree.

\proofstep{3}{The endpoint \(M=t=3I,\ B\le I\)}\hypertarget{proofstep:5021205}{} Now suppose \(M=t=3I\) and \(B\le I\). 

Take \(X=I/2,\ W=A+\ell,\ Y=(M-W)/2\), and retain
the gains and the choice of \(r_c\) in \eqref{calc:157c}--\eqref{calc:157g}.
Here \(q=0,\ z_E=\beta+c\). We obtain
\begin{equation}\label{calc:212d}
\fitmath{.86\linewidth}{\psi_H(-c T_4(x_*))}
\end{equation}
as the joint quotient. Indeed \eqref{calc:157e}--\eqref{calc:157g} still
give \(v x_*\ge X\). The test trace is strictly
ordinary by \eqref{calc:148d}, and the second minor has order
\(\ge 3I/2>(M-B)/2\) by the argument of \eqref{calc:157h}
before its final strict inequality. These bounds hold
also on the residual ideal \(v y\ge Y\) by \eqref{calc:157c}.
The source trace reaches \eqref{calc:144e}, and \(2X>(D_0-A)/2\).
Thus \eqref{calc:126c} applies, retaining the cube, using
\(4X>(M-B)/2\), the strict test trace on its
products, and \(3X+W-B>(M-B)/2\).
On the residual ideal \(4Y+B>M,\ 3Y+W>M\), giving
the two translations of \eqref{calc:148a}. The centre cube is
killed by \(3X+W>M\) unless \(\ell=0\). In the latter
case \eqref{calc:157f} replaces \(x_*\) by
\(r_c(D_2-d_H(1))/z_E\) with positive relative gain
over \(X\). Expand \(1/z_E\) geometrically.
For \(r_c\in D\) products gain \(A+B\) on tracing.
For \(r_c\in RH,\ r=I/2\) first trace the \(D\)-factor
to \(R\), gaining \(I/2\), then trace from \(RH\),
gaining \(I+r\). Both exceed \(A\). This proves \eqref{calc:212d}.

Write \(s_H=d_H(1)\) and \(a'\) for an ordinary raw
coefficient of \(\kappa_D\), of order \(-A-2\ell\)
if ramified and zero coefficient otherwise. Then
\begin{equation}\label{calc:212e}
\fitmath{.86\linewidth}{N_D a'\equiv
 \begin{cases}
       C_4\alpha & B<I,\\
       \alpha^4+C_2\alpha^2+C_4\alpha & B=I
 \end{cases}
                   \pmod{v>-6I-2B}.}
\end{equation}
Indeed test on \(v y\ge B/2\). The trace and second
minor in \(N_D(1+y)\) have orders at least
\(A+B/2,\ I+B\), the third has order \(>2B\),
and the fourth order at least \(2B\).
Hence by \eqref{calc:144b}--\eqref{calc:144d} the raw coefficient through
order \(-A-B/2\) is \(D_4 b_\alpha\) for \(B<I\),
with \(\alpha+D_2 r_\alpha\) added at \(B=I\).
The mixed quartic terms gain positive order. This gives
\eqref{calc:212e}, including cancellation of the entire right side
at \(B=I,\ \ell<I/4\).

When \(2\ell=B/2\), put
\(w_c=N_{E/D}r_c,\ z_D=\beta+w_c\) and let \(\Delta\)
represent \(\psi_D(z_D N_{E/D}y)\) by \eqref{calc:130b}.
Then
\begin{equation}\label{calc:212f}
\fitmath{.86\linewidth}{v\left(x_*-\frac{(D_2-s_H)r_c+\Delta}{z_E}\right)
               >V_0=(M-A-2\ell)/2=X+(I-B)/4 .}
\end{equation}
In fact test \eqref{calc:157e} on \(v y\ge(M-A)/2>Y\).
The substitution \eqref{calc:127d} gains \(2I-B>A-B\),
the trace to \(D\) reaches \eqref{calc:144b} by \(\ell>0\),
and \(T_1(r_c y)\) has order
\(\ge A/2+\ell-B>-B/2\). Thus \eqref{calc:148h} gives \eqref{calc:212f}
by closed-ideal duality. One has
\(v(\Delta/z_E)=V_0\) and
\(N_{E/D}\Delta\equiv-a'z_D\) to positive relative order.
Also \(N_D z_D\) agrees with \(n_d^2\) to positive
relative order by \(w_c\equiv c\) to such precision.
For this last assertion use \(r_c^2/c\) from \eqref{calc:127d}
and the trace gain \(\ell\) in its relative norm.

In \eqref{calc:212d} the required gain over \(4X\) is \(I-B\).
For \eqref{calc:212f} the odd mixed terms gain \(W-B>I-B\),
the middle ones gain \(\Gamma=I-B/2>I-B\),
and the pure error gains strictly more than \(I-B\).
At \(B=I,\ \ell<I/4\) instead use \eqref{calc:157f}, with
\(\Delta=0\) and positive gain over \(X\). In this case
take the norm of the factored expression, so even
if \(\Gamma=0\) the mixed terms of
\(N_{E/H}(D_2-s_H)\) still gain \(I\) by the quartic
over \(F\). The norm of \(r_c\) agrees with \(c^2\) by \eqref{calc:127d}
when \(B<I\) or \(r=I/2\). At \(B=I,\ r<I/2\) only
positive precision is needed. In the trace-one projection
of \eqref{calc:127f}, \(c_R\) agrees with \(c\) relatively
to order \(I-r\), and \(N_{D/R}r_c\) with \(c_R\) to
order \(I/2\). Since \(N_{R/F}c_R\) agrees with \(c_R^2\)
to order \(I\) by the trace gain and \(e>I\), the resulting
precision is at least \(I/2\), also in the split case.
This uses no positivity assumption on \(R_0\) of \eqref{calc:127f}.

The \(D_2\)-term now gives \eqref{calc:212c}, the \(s_H\)-term
is killed for \(B<I\), and at \(B=I\) gives
\(\psi_F(\alpha^3/n_d)\). Indeed
\(s_H^4\equiv\alpha^2\) to positive relative order.
The \(\Delta\)-term gives
\(\psi_F(N_D a'/(\alpha n_d))\), also correct for
\(\Delta=0\) by \eqref{calc:212e}. In each conversion use
\(\psi_H(m)=\psi_F(N_H(m/s_H))\) at \(v m\ge-B\)
by \eqref{calc:130b}, with \(N_H s_H\equiv-\alpha\)
to positive relative order and \(N_H P(-c)\) agreeing
with \(n_d^4\) to positive relative order. All these
leading phases are signs. By \eqref{calc:212e} their product is
exactly \eqref{calc:212b} and the stated constant-projection sign.
This proves \eqref{calc:212a} in the remaining order, and \eqref{calc:189f}
gives the signed descent.
\end{proof}

\subsection{Endpoints of the equidistant interval}

\begin{lemma}[High-test endpoints and equidistant corrections]\label{calcs:D4.35}
At the high-test endpoint \(M=3B\) of
\eqref{calc:208a}--\eqref{calc:208b}, with \(B>F_*\),
the surviving test fourth term vanishes on the selected
stationary class. In the displaced equidistant family the source
correction is \eqref{calc:212b} for \(M\ge3I\), and
\eqref{calc:213b} for \(M<3I,\ B>\epsilon\). At \(M=3I\), \(B=I\), the constant projection
retains the additional quadratic-character digit. These
comparisons use the individual type and projection identities.
\end{lemma}
\begin{proof}
In \eqref{calc:208a}, \eqref{calc:208b} the average is the one checked after \eqref{calc:202d}. At \(B>F_*\), \(M=3B\) the surviving test term of \eqref{calc:193c} is invariant modulo orders \(>X=B/2\). When \(B>A\), averaging at \(P=B\) is legitimate since \(P-X-(B-A)/2=A/2>0\), and selects a class of order at least \(X+\min(t-D_0,B-A)/2>X\). When \(B<A\), use \(Y=(M-A)/2\). The inequalities \(2Y>D_0-A,\ 2Y+I/2=M-F_*>M-B\) kill both norms on the closed averaging ideal. Thus in either case the endpoint term disappears. In \eqref{calc:208b} restoring the second relative trace change does preserve its ordinary range since
\(\min(m'+2i,2m')>s-2i\) by \(s<6i\). At scale \(-M\) the three new coefficient bounds there all exceed \(2B\) and \(M/2\) by \(M\ge3B,\ B>I\). At \(-D_0\) they preserve \eqref{calc:192b} by \(2C>I,\ V<C\). For the exterior list the two height tests and the four grade margins after \eqref{calc:197a} apply without \(D_0>3I\), since \(u>0,\ V<I-C,\ h'>2A\) for the higher shifts. The new coefficient need only be ordinary above \(I\) at the test unit. These checks use the individual type and projection identities, including the transported scalar refinement in \eqref{calc:201a}.

\proofstep{1}{Joint estimates on the stationary sets}\hypertarget{proofstep:5027597}{}  The joint proof need only be made at the stationary centre and on the residual ideal. This avoids extending the test refinement on grade \(j\) in \eqref{calc:157a} to a test of depth \(t>4B\). For \(B\le I,\ M>3I\), the three traces are ordinary on \(v y>Y=(M-W)/2\). On that ideal \eqref{calc:157e} holds. Testing above \((M-A)/2\), the second-minor substitution gains \(2I-B\) for \(B<I\) and at least \(I/2\) for \(B=I\), sufficient for \(A-B\). In the latter case take the trace-one projection in \eqref{calc:127f} if \(r<I/2\), and the approximation in \(RH\) if \(r=I/2\). The latter only uses \(RH/H\) of trace gain \(I/2\), even if \(E/D\) splits. Thus \eqref{calc:157f} gives \(v x_*\ge X=M/2-I\).

At the centre the test trace is strictly above \((M-B)/2\) by testing \eqref{calc:157e} at \(y=b/z_E\) for \(b\in H,\ v b\ge-(M+B)/2\). These inputs have order at least \((M-B)/2>Y\). The three phases vanish by the gains \(A-B,I,2A-B\) on products, as in \eqref{calc:148d}. Duality on the closed ideal gives strictness, in particular when \(B=I,\ell=0\). On the residual ideal the trace bound \(Y+W-B>(M-B)/2\) suffices. The second minor at both sets is above \(M/2\). For \(B<I\) use \(2X+\Gamma=M-I-B/2\). For \(B=I\) the pure error gains \(p_*+2\ell=I/2\), the polars gain \(W-B\ge I/2\), and \eqref{calc:157g} and the product estimate give the same gain on the approximant. In \eqref{calc:157d} the source trace reaches the refinement at \(D_0/2-I\) for \eqref{calc:212a}, or \eqref{calc:131e} for Proposition~\ref{calcs:D4.7}, and \(3X+A>M,\ 2X>(M-A)/2\). All denominator errors and the higher coefficients are then killed as in \eqref{calc:157d}. For \(B<I\) the remaining fourth term requires gain \(4I-M-B<I-B\), supplied even on the pure fourth error by \eqref{calc:157f}. At \(B=I\) the term is trivial. This proves the required implication also beyond the original range of \eqref{calc:157a}. At \(M=3I\) keep the separate calculation \eqref{calc:212d}--\eqref{calc:212f}.

The two source formulas are the two depth ranges of the
calculation following \eqref{calc:212b}. Its use requires
\(B+g>u\), automatic when \(M\ge3I\). At \(M=3I\)
the change of the constant coefficient has order at least
\(2I\), so \(\kappa\) can detect it only at \(B=I\).
The case \(B>I\) uses the \(A>B\) calculation of
Proposition~\ref{calcs:D4.7} with gain \(B-I\) in the norm approximation,
using \(D_0>2B\).
\end{proof}

\begin{proposition}[The central equidistant interval for larger test breaks]\label{calcs:D4.36}
Keep the displaced equal-increment setting of
\eqref{calc:212a}--\eqref{calc:212f}, but suppose \(M<3I\).
Put \(g=(M-D_0)+(M+vd)>0\) and \(\epsilon=u-g\).
All signed comparisons, including those for dominating
scalars, hold when
\begin{equation}\label{calc:213a}
\fitmath{.86\linewidth}{B>2\epsilon .}
\end{equation}
This includes the entire external range \(\epsilon<0\).
\end{proposition}
\begin{proof}
Use the shifted or unshifted coefficients of \eqref{calc:144a}--\eqref{calc:146a}.
Put
\begin{equation*}
\fitmath{.987\linewidth}{\sigma=M-D_0,\quad \lambda=M+v d,\quad g=\sigma+\lambda>0,
  \quad v_0=3I-M,\quad \epsilon=v_0-\lambda=u-g,\quad
  a_0=I-B\ge v_0/3 .}
\end{equation*}
For \(\epsilon<0\) no surviving common coefficient is needed.
For \(q\ne0\) we have \(M=h>3B,\ \lambda=0\),
so \(a_0>v_0/3,\ B>2v_0\). Make each calculation
also at \(c=0\) and divide by that reference.

\proofstep{1}{The two actual label corrections}\hypertarget{proofstep:5032027}{} 

Set \(P_0=P(0),\ J_d=P_0+n_d^2\), where \(n_d=N_H d\);
\(v J_d=-4M\). Formula \eqref{calc:212b} is replaced by
\begin{equation}\label{calc:213b}
\fitmath{.86\linewidth}{\mathcal R(Q(\beta))
                    =\psi_F(-C_4 n_d/J_d).}
\end{equation}
This is the calculation following \eqref{calc:212b}, since
\(g=|D_0+vd|\) and \(B>2\epsilon\) imply \(g+B>u\).
It includes the squared reference and retains the products
of repeated scalar lines in the denominator.

Write \(z_*=\gamma+q,\ V_*=\alpha z_*/Q(\gamma)\),
and \(C=E_2(D_2\beta)\) as in \eqref{calc:145a}.
For \(t<4B\) use \eqref{calc:154a} with this true unit.
The trace gain \(A>B\) suffices as in \eqref{calc:212a}, and
\(v V_*=M-2B+(M-k)>5I/6\) since \(M\ge3B\).
Thus \(2vV_*+A>D_0\) and \eqref{calc:145a} applies.
All scalar norm terms above the trace are killed
by \(M+I>4B,\ M>3B\) when a scalar is present.
The extra compact factor is precisely
\begin{equation}\label{calc:213c}
\fitmath{.86\linewidth}{\psi_F(C\alpha q/J_d).}
\end{equation}
Indeed for this coefficient calculation
\(1/Q(\gamma)\) can be replaced by
\((\gamma^2+n_d)/J_d\) to relative precision
\(\min(I,B)\), since \(\gamma^4\) agrees with
\(-P_0\) to precision \(I\), and \(v(\Tr_H d) \ge-M+\lambda+B\). The gain needed is at most
\(I-vV_*\le v_0-2a_0<\min(I,B)\), so the quadratic
coordinate is \(\alpha q/J_d\) as asserted.
For \(t>4B\) the common test coefficient needs
no differential and \eqref{calc:213c} is one.

We use the normalized expressions as in \eqref{calc:212a}.
The displacement at \(-d\) is
\begin{equation*}
\fitmath{.987\linewidth}{H_2+H_4=\frac{C_2 d^2+C_4 d}{P(-d)},\quad
 v H_2\ge2I-2\epsilon,\quad v H_4\ge3I-3v_0+\lambda .}
\end{equation*}
Both exceed \(B\). The second summand is killed by
the test and scalar on \(H\), since
\(v(d H_4)\ge-2\epsilon>-B\). Here and below the
scalar on \(H\) means \(\chi_H=\chi\circ N_H\),
ordinary on orders \(>(M-B)/2\) for its trace and
on \(>M/2\) for its full linear law at \(q\).
In particular \(vH_4>M/2\) when \(q\ne0\).
The first summand is retained as the full
\((\xi\chi_H)(1+H_2)^{-1}\).
The projection of \(\kappa\) contributes just
\begin{equation}\label{calc:213d}
\fitmath{.86\linewidth}{\psi_F(\alpha C_2 n_d/J_d).}
\end{equation}
In fact for \(H_2\) the needed relative precision
is at most \(2(\epsilon-a_0)<B\) and \(<I\).
Replace \(d^2\) by \(-n_d\) and \(P(-d)\) by \(J_d\)
to these orders using the trace and minor gains.
For \(H_4\) use \(d/J_d\) in its place after removing
\(C_4\), since \(vH_4>B\); the constant projection
of \(d\) in the basis \(1,c^{-1}\) is \(q+\Tr_H c\).
Its trace part is killed. If \(q\ne0\), then
\(vH_4-2B\ge I-3v_0+2a_0>0\), using
\(B>2v_0,\ a_0>v_0/3\).
The denominator in reducing the full normalized
polynomial to its constant coefficient has only
higher errors here. Indeed its inverse coefficient
gains \(B\) in the scaled basis by \eqref{calc:170b}, and all the
displacements have order \(>B\). This proves \eqref{calc:213d}.

\proofstep{2}{Joint localization for \(B<I\)}\hypertarget{proofstep:5035834}{} 

We use \eqref{calc:157c} with \(B<I\), so
\begin{equation*}
\fitmath{.987\linewidth}{\ell=B/4,\quad W=A+\ell,\quad\Gamma=I-B/2,\quad
 X=(I-v_0)/2,\quad Y=(M-W)/2,\quad
 V_0=X+a_0/4=(M-A-B/2)/2 .}
\end{equation*}
Put \(z_E=\beta+d,\ x_a=D_2 r_d/z_E,\ x_b=x_*-x_a\),
where \(r_d\in RH\) is from \eqref{calc:127d}.
The test of \eqref{calc:157f} gives
\begin{equation*}
\fitmath{.987\linewidth}{v x_a\ge X+\lambda/2,\quad v x_b\ge V_0,\quad
 v x_*\ge X'=X+\min(\lambda,a_0/2)/2 .}
\end{equation*}
The omitted \(H\)-representatives gain \(a_0>a_0/4\)
above \(X\). At the centre and on \(v y\ge Y\)
the first test trace is ordinary by \eqref{calc:148d}
and the trace gain. The second minor has order
at least
\begin{equation*}
\fitmath{.987\linewidth}{\min(2X+I,\ 2V_0+\Gamma)
                     =\min(2I-v_0,\ M-A+a_0),}
\end{equation*}
by the product estimate and \eqref{calc:127d} at \(x_a\),
with polar gain \(W-B\). This is strictly test-ordinary
since \(B+2a_0>\epsilon\).
In particular when \(q\ne0\) only \(T_2(x_b)\)
can contribute in \(qN_H T_2(x_*)\), since
\(2X+I>M/2,\ X+V_0+W-B>M/2\) and the final polar
gains \(B>2v_0\).

The ratio of integrands is \eqref{calc:192g}, retaining the
entire \((\xi\chi_H)(1+T_4)\). Here \(X+\ell>D_0/2-I\)
reaches the trace law of \eqref{calc:144a}, and
\(2X>(M-A)/2\). The product estimates are
\begin{equation*}
\fitmath{.987\linewidth}{5X+W>M,\quad 6X+I>M,\quad 4X+2W-A>M,\quad
  4X+2W-B>M,\quad 8X-M>-v_0 .}
\end{equation*}
They suffice as in \eqref{calc:192g} since
\(6X+\Gamma+B>M,\ 4X>2v_0\), and the ground
second coefficient has order \(\ge2X+I>M/2\).
The test fourth norm is ordinary since
\(8X'>(M-\lambda)-B\), by \(I+B>3\epsilon\)
and \(2I+a_0>3v_0\).
The cube vanishes since
\(3X'+W-M\ge (B/2-v_0+3\min(\lambda,a_0/2))/2>0\).
For the second branch use \(B/2+3a_0/2=I/2+a_0\).
On the residual ideal
\begin{equation*}
\fitmath{.987\linewidth}{4Y+B+\lambda-M=B/2-\epsilon>0,\qquad
 8Y>M,\qquad 2Y+\Gamma>M/2 .}
\end{equation*}
Thus the translations of \eqref{calc:148a} give the ratio at the centre.

The required fourth-norm gain over \(4X\) is
\(a_0+\epsilon\). The odd and middle mixed terms
gain at least \(W-B,\ \Gamma+a_0/2\), respectively,
both strictly sufficient. Also \eqref{calc:127d} at \(r_d\)
gains \(2\Gamma=I+a_0\). Consequently the pure
\(x_a\) term gives the full \(H_2\) factor, since
\(N_{E/H} D_2=C_2\). In making these substitutions
for a dominating scalar one can keep the factor
\(1+T_4(x_a)\) intact. Indeed
\(8V_0-M=I+2a_0-3v_0>0\) by \(B>2v_0\)
and \(3a_0>v_0\), and \(4X+4V_0>M-B\).
All removed mixed terms are above \(M-B\) when
a scalar is present and above the test cutoff
\(M-\lambda-B\) in either case. The remaining
arithmetic factor is therefore
\begin{equation}\label{calc:213e}
\fitmath{.86\linewidth}{\psi_H(-c T_4(x_b))\,
 \psi_F\!\left(-q\,[\Tr_H T_4(x_b)+
                                      N_H T_2(x_b)]\right).}
\end{equation}
For \(\epsilon<0\) this factor and \eqref{calc:213b}--\eqref{calc:213d}
are one, since \(q=0\) and
\(4V_0=M-B-v_0\).

\proofstep{3}{Norm evaluation through the source tower}\hypertarget{proofstep:5038929}{} 

Let \(\epsilon\ge0\), and write \(T=N_{E/D}x_b\),
\(w=N_{E/D}r_d,\ z_D=\beta+w\). Then
\begin{equation}\label{calc:213f}
\fitmath{.86\linewidth}{T\equiv -(D_2 r_\alpha+D_4 b_\alpha)/z_D
                            \pmod{v>2V_0+\epsilon/2}.}
\end{equation}
We use the closed test of \eqref{calc:212f} at
\(v y\ge (M-A)/2-\epsilon/4>Y\).
The substitution margin in \eqref{calc:127d} is \(I/2-\epsilon/2>0\);
the trace to \(D\) reaches \eqref{calc:144b} by \(B>2\epsilon\).
Retain both trace norms as
\(G=d_H(q)-d_H(1)r_d\), using \(d_H(0)=0\);
their inputs have the required strict margins by
\(A+B/2-B>\epsilon/2\). With the representative
\(\Delta\) at \(z_D\), duality gives
\(v(x_b-(\Delta+G)/z_E)>V_0+\epsilon/4\).
In the relative norm all mixed terms gain
\(\ell>\epsilon/2\), so as in \eqref{calc:205a} this gives
\begin{equation*}
\fitmath{.987\linewidth}{T\equiv -a'/z_D-\alpha(q+w)/Q(\beta)
                         \pmod{v>2V_0+\epsilon/2}.}
\end{equation*}
Here \(a'\) is the raw coefficient of \(\kappa_D\).
Test on \(v y\ge(B-\epsilon)/2\) as in \eqref{calc:212e}.
The four increments have respective lower orders
\(A+(B-\epsilon)/2,\ B-\epsilon+I,\  A+3(B-\epsilon)/2,\ 2B-2\epsilon\).
All are ordinary, and the third is killed.
Hence
\(v(a'-\alpha-D_2r_\alpha-D_4 b_\alpha)>-A-B/2+\epsilon/2\),
by \eqref{calc:144b}--\eqref{calc:144d}. The terms with \(\alpha\)
combine, up to sign and terms containing two,
to \(\alpha(\beta+q)/Q(\beta)\).
Its excess above \(2V_0\) is \(3a_0/2+M-k>\epsilon/2\),
including \(M=3B\) by the strict upper gap there.
This proves \eqref{calc:213f}.

The quartic norm raises the precision in \eqref{calc:213f}
to \(>2\epsilon\), by \(I>2\epsilon\).
Also \(N_D z_D\) agrees with \(J_d\) to relative
order \(>2\epsilon\): use
\(N_D w=N_HN_{E/H}r_d\) and \eqref{calc:127d};
the mixed terms with \(\beta\) have gain \(I\).
Consequently
\begin{equation*}
\fitmath{.987\linewidth}{N_D T\equiv(C_2\alpha^2+C_4\alpha)/J_d
                              \pmod{v>8V_0+2\epsilon}.}
\end{equation*}
\proofstep{4}{Fourth norm evaluation in both scalar cases}\hypertarget{proofstep:5040997}{} 

Combine the trace of the fourth minor with the test
term in \eqref{calc:213e} before the adjunction. This changes
\(c\) into \(d\) exactly, even on the reference \(c=0\).
We have \(v(dT_4(x_b))\ge-B-\epsilon\) by
\(4V_0=M-B-v_0\). Since \(B>2\epsilon\), divide by
\(s_H=d_H(1)\) and apply \eqref{calc:130b} at one. Using
\(N_H s_H\equiv-\alpha\) to relative order \(B\) gives
\begin{equation}\label{calc:213g}
\fitmath{.86\linewidth}{\psi_H(-dT_4(x_b))
      =\psi_F\left(-\frac{n_d(\alpha C_2+C_4)}{J_d}\right).}
\end{equation}
Indeed \(v(n_d/\alpha)+8V_0=-2\epsilon\) and
\(N_H T_4(x_b)=N_D T\), so the precision just proved
suffices, and the sign inside is immaterial. This
supplies both \eqref{calc:213b} and \eqref{calc:213d}.

Only \(\psi_F(-qN_H T_2(x_b))\) remains. It is one for
\(q=0\). For \(q\ne0\) put \(\rho=\epsilon-2a_0\).
We use \eqref{calc:216d} and the common odd-phase evaluation following it
with \(f=I/2,\ d_1=D_2,\ K=C_4\). Here are the domain
checks so this use does not assume the strict tower.
We have \(vT_2(x_b)\ge2V_0+\Gamma=(M-\rho)/2\).
If \(\rho<0\) both this character and \eqref{calc:213c} are trivial.
Otherwise \(B>\rho\), so \eqref{calc:130b} applies. In the substitution
of \eqref{calc:127d} at \(w_q=d_H(q)\) the margin is
\((M-3B)/2+I-f>0\), and in \eqref{calc:148h} the two norm margins
are \((M-3B)/2,\ M/2+A-3B>0\). The trace reaches \eqref{calc:144b}
since \(V_0-M/4-B/2+B/4+A/2=(M-2B)/4>0\).
For the last test the order of \(D_2 r_{w_q}/z_E\)
is at least \((M-A)/2-\rho/4\), within \eqref{calc:213f}.
The extra \(G\) there is invisible since
\(v(G/z_E)\ge V_0+3a_0/4>V_0+\epsilon/4\) by \(M>3B\).
Thus \eqref{calc:216d} applies, also if \(D_2=0\).
For \(w=N_{E/D}r_d\) we used that \(N_R w=N_H N_{RH/H}r_d\),
so the inner precision \(I-B/2\) rises to at least \(I\)
in the outer norm. The square has the same precision
by the trace gain in \(R/F\).

We obtain the second summand of \eqref{calc:219a} in the exponent,
with deficit at most \(2\rho\). Its first summand is
killed by \(M-2B>2\epsilon\). By \eqref{calc:219b}, \eqref{calc:144d}, \eqref{calc:145f}
the answer is precisely \eqref{calc:213c}, since \(M-2B>I/2\).
All uses of \eqref{calc:144b} at one have inner order at least
\(-\epsilon/2>-I/4\). This proves, without separating the two terms in \(n_d\),
\eqref{calc:213a} including the reference.
\end{proof}

\begin{lemma}[Scalar corrections in both displaced families]\label{calcs:D4.37}
At odd \(s>10e\), use the displaced strict-pair family
\(D_0<3I\) of \eqref{calc:208b}, or the displaced
equal-increment family of \eqref{calc:212a}. With their common
notation \(A=I+f\), \(D_0=I+3f+V\), and
\(u=I-f-V\), the genuine quadratic displacement coefficient
\(h_2\) and \(C_2=N_Dd_1\) satisfy
\[
 v(h_2-C_2)>-2I-4f+2u.
\]
The scalar endpoint and list transfers remain valid. For
\(B>\epsilon\), the additional list factor is
\[
 \psi_F\!\left(\frac{K n_d}{P(0)+n_d^2}\right),
 \qquad n_d=N_Hd,
\]
where \(K\) is the fourth-norm coefficient of
\eqref{calc:194c} in this common scale.
\end{lemma}
\begin{proof}
We use the scale of \eqref{calc:189f}, at odd \(s>10e\). For strict pairs
assume \(D_0=s/4<3I\) with \(I=i/2,\ f=l/4\) as in \eqref{calc:208b}.
For equal increments at \(s<2w\) use \(I=w/6,\ f=I/2\)
as in \eqref{calc:212a}. Thus
\begin{equation*}
\fitmath{.987\linewidth}{\begin{gathered}
     I/2\le f<2I/3,\quad A=I+f,\quad D_0=I+3f+V,\quad
     u=2A-D_0=I-f-V,\\
     V\ge0,\qquad 0<u<I/2,\qquad u<f,\qquad
     V>0\text{ if }f=I/2 .
 \end{gathered}}
\end{equation*}
Write \(D/R/F\) for the arithmetic tower and
\(P_*=P+\mathcal H,\ \mathcal H=h_3 X^3+h_2 X^2+h_1 X\)
for the genuine quartics of \eqref{calc:208b} or \eqref{calc:144h}.
We use \(d_1\) for the second-minor representative
and \(C_2=N_Dd_1\). We use \eqref{calc:194c} with allowance
\(u\) and \(K=N_D\rho_1\), taking \(\rho_1=D_4\) in \eqref{calc:144a}.
Its two domains require \(2u<I,\ u<f\). Its norm
precision is \(\min(I,2f)>2u\), also by \eqref{calc:144c} in
the equal case. We have
\begin{equation}\label{calc:214a}
\fitmath{.86\linewidth}{\begin{aligned}
 v h_3+D_0,\ v h_1+3D_0&\ge A+V,\\
 v h_2,\ v C_2&\ge -2I-4f,\\
 v(h_2-C_2)&>-2I-4f+2u .
 \end{aligned}}
\end{equation}
The last line replaces \eqref{calc:194d} when \(2f-I\le u\).

For equal increments these are \eqref{calc:144b}, \eqref{calc:144h} using
\(3D_0-4A\ge A+V\). In the strict case the first
two bounds are \eqref{calc:192b}, \eqref{calc:208b}. Put \(s_R=d_R(1)\)
for the norm representative of \(R/F\) and \(\eta=-N_R s_R\).
Let \(d'\) represent \(\psi_R(N_{D/R}y)\) for the raw trace,
of order \(-I/2-f\). On \(v y>-A/2\) the relative trace
has order \(>f-A/2>-I/2\). Thus the tower formula gives
the choice
\begin{equation}\label{calc:214b}
\fitmath{.86\linewidth}{d_1=d'+s_R.}
\end{equation}
Both uses of \eqref{calc:130b} are in their domains, the first
after the conductor shift by \(I\) over \(R\).
The mixed terms in \(N_D(d'+s_R)\) have relative gain
\(\ge I>2u\) over order \(-2I-4f\) by \eqref{calc:139c}.
The norm of \(d'\) agrees with \(N_R\delta_R\) to precision
\(\min(2f,I+f)\) by \eqref{calc:130c}, while \(N_Ds_R=\eta^2\).
These are the two squares in \(h_2\). The remaining
terms \(\Tr_R(\delta_R\bar p_R)\) and
\(\eta\Tr_R(p_R+\delta_R)\) gain at least
\(\min(I-V,2f-V)>2u\) by \eqref{calc:208b}, since
\(I-V=f+u,\ 2f-V-2u=4f-2I+V>0\).
This proves \eqref{calc:214a}. In particular removing the relative
trace norm before choosing \(d_1\) could lose the term
\(\eta^2\).

\proofstep{1}{Scalar lists and additive transport}\hypertarget{proofstep:5046570}{} 

Take \(0<g\le u,\ \epsilon=u-g\) as in \eqref{calc:196a},
\(k_d=-v d,\ \lambda=M-k_d,\ \sigma=M-D_0\).
The scalar list and both additive transfers of \eqref{calc:196a}
apply with \(I\) for the first gain. In both cases
use \(r_i\in R\) of square and norm precision \(I\).
The second-minor scaling in \eqref{calc:196a} gains \(2I\) by \(2f\ge I\).
On a line of height \(h_i\) and gap \(g_i\le u\) write
\(\epsilon_i=u-g_i,\ M_i=\max(D_0,h_i),\ \lambda_i=M_i-h_i,\ X_i=(I-\epsilon_i)/2\).
Then \(X_i=(f+V+g_i)/2\) reaches \eqref{calc:192a} or \eqref{calc:144e}
by rounding. With \(Y_\pm=(M_i-A)/2\pm\epsilon_i/4\),
\begin{equation*}
\fitmath{.987\linewidth}{\begin{gathered}
 2(Y_--X_i)=f-\lambda_i-\epsilon_i/2>0,\qquad
 3Y_-+A-M_i=(M_i-A)/2-3\epsilon_i/4>0,\\
 5X_i+A-h_i=3I/2-f-3\epsilon_i/2+2\lambda_i>0,\qquad
 6X_i+I-h_i=2(V+g_i+\lambda_i)>0 .
 \end{gathered}}
\end{equation*}
We use \(\epsilon_i+\lambda_i\le u<f,\ \epsilon_i<I-f\).
Thus the fourth norm is removed as a full unit as in
Proposition~\ref{calcs:D4.11}, and \(4Y_-=h_i-2\epsilon_i>h_i/2\).
The two scalar norm increments agree to order
\(\ge2I-\epsilon_i>h_i/2\) by \eqref{calc:214a}.
The denominator and cube estimates of \eqref{calc:196a} use only
\(I>2u,\ V+g_i>0\). This proves \eqref{calc:196a} on these lines.

For external lines use \eqref{calc:208b} in the strict case.
At equal increments with \(\epsilon_i<0\) use the midpoint
\(Y=(M_i-A)/2\), where \(4Y>h_i\).
At the centre \(v x_i\ge X_i,\ 4X_i>h_i/2,\ 2X_i+I>M_i/2,\ 3X_i+A>M_i\). The fourth norm gives \(C_2 z_i^2/P(-z_i)\)
by \(4X_i+2I>h_i\). The \(C_4\) term is killed since
\(2h_i+4A<4M_i\). Thus \eqref{calc:168b} has no extra residual factor.

For transfer \(\mathcal H-C_2 X^2\) has excess at least
\(A+V\) by \eqref{calc:214a}. The estimates preceding \eqref{calc:196a} use
\(2f+2V+g>I,\ V\ge0,\ g>0\).
We use the formal character bound of \eqref{calc:208b} in the strict case
and the exact transport through grade \(s-w\) of \eqref{calc:144a}
in the equal case, since \(2f+2V+g>D_0-A\).
Thus \eqref{calc:196b} applies, including \eqref{calc:196g}'s derivative projections.
For \(B>\epsilon\), \eqref{calc:195a} and \eqref{calc:194f} give the extra list factor
\begin{equation}\label{calc:214c}
\fitmath{.86\linewidth}{\psi_F(K n_d/J_d),\qquad J_d=P(0)+n_d^2,\quad
         n_d=N_Hd .}
\end{equation}
All odd lines then have gap \(>u\), and the even calculation
retains products at every occupied grade.
\end{proof}

\subsection{Smaller test breaks and the relative midpoint}

\begin{proposition}[Smaller test breaks in both displaced families]\label{calcs:D4.38}
In either displaced family of \eqref{calc:214a}, with
\(\epsilon=u-g\), the signed comparison holds with all
scalar translates whenever
\begin{equation}\label{calc:215a}
\fitmath{.86\linewidth}{B\le2\epsilon,\qquad B<I-\epsilon .}
\end{equation}
\end{proposition}
\begin{proof}
We use the joint fourth-norm calculation of
Proposition~\ref{calcs:D4.12}, from \eqref{calc:196d} through
\eqref{calc:196h}, with \(I\) for the first gain. Write
\(b_0=\max(B,\epsilon),\ m=M-A\),
\(X_c=(I-\epsilon)/2,\ Y_-=m/2-b_0/4,\ Y_+=m/2+(b_0-B)/4\). Now
\begin{equation*}
\fitmath{.987\linewidth}{B<2I/3,\quad b_0<I-\epsilon,\quad
 \Gamma=I-B/2>2I/3>f,\quad W-B=A-3B/4>I .}
\end{equation*}
In \eqref{calc:196d} \(I-B>\epsilon\) kills the error in \(s_\zeta\)
after squaring, and \(2I-2B>2\epsilon\).
The mixed norms require only
\(\Gamma,W-B>\epsilon+b_0-B\), by \(2\epsilon<I\)
if \(B<\epsilon\) and \(\Gamma>\epsilon\) otherwise.
The doubled terms vanish by \(I>b_0+\epsilon\).
Both uses of \eqref{calc:194c} are valid by \eqref{calc:214a}.

We have
\begin{equation*}
\fitmath{.987\linewidth}{\begin{aligned}
 2(Y_--X_c)&=f-\lambda-b_0/2>0,\\
 2Y_-+\Gamma-M/2&= I-(b_0+B+\epsilon+\lambda)/2>0,\\
 4X_c+2Y_-+\Gamma-M&=2I-f-2\epsilon-(b_0+B)/2>0 .
 \end{aligned}}
\end{equation*}
For the second use \(b_0\le2I/3,\ \epsilon+\lambda\le u<I/2\),
and for the third use \(b_0<I-\epsilon\).
These two bounds suffice in place of comparing the minor
on the ideal with the stronger centre bound \(2X_c+I\).
The first trace reaches the groups of \eqref{calc:196f} by \(I/2-3B/4>0\).
The substitutions in \eqref{calc:196e} have positive margins
\(I-f+\lambda-b_0/2,\ A/2-3B/4-b_0/4\).

We use \(5X_c+W>M,\ 6X_c+I>M\) as in \eqref{calc:214a},
and \(4X_c-m=V+g+\lambda>0\) for the source norm.
The higher products in \eqref{calc:196f} vanish by the third
displayed inequality at the residual arguments.
Here \(3Y_-+W-M=m/2-(3b_0-B)/4>0\)
and \(4Y_->k_d/2\), the latter by
\(k_d=4f+2V+\epsilon+2\sigma\) and
\(\epsilon+2b_0<2I\). Thus the two translations,
\eqref{calc:196g} and \eqref{calc:196h} retain precision \(I>2u\).
For the cube the first square replacement requires only
\(\Gamma>M-W-3X_c=(f-V-\sigma-B/2-3\lambda)/2\).
In \eqref{calc:125c} the projected gain is \(\Gamma+B/2=I\)
and \(D_0+I>A+3f\). We only use
\(v d_1\ge-f-I/2\), also when \(d_1=0\).

We use the centre comparison of \eqref{calc:196h} with \eqref{calc:214a}.
The constant projection is killed by \(2I-2\epsilon>2B\).
The compact unit has order at least \(M-2B>I\), by
\(M>5I/2\). It is ordinary by \eqref{calc:208b} or \eqref{calc:145a},
and any scalar second minor is killed by \(M+I>4B\).
The test step is \eqref{calc:154a} since \(D_0>3B\) and \(A>B\).
Thus \eqref{calc:170e} proves \eqref{calc:215a}, including the two scalar endpoints when \(q\ne0\).
\end{proof}

\begin{lemma}[The relative midpoint after two trace changes]\label{calcs:D4.39}
In the twice-shifted strict-pair setting of \eqref{calc:208b}
with \(D_0<3I\), the relative compact label before the second
trace change is already ordinary on
\[
 vy>(D_0-A)/2.
\]
Hence \eqref{calc:142g} applies directly to the genuine
compact polynomial. The second-minor representative can be
chosen as in \eqref{calc:216b}, with its norm agreeing with
the quadratic displacement coefficient \(h_2\) to relative
order \(>2u\). The repeated scalar endpoints and transfer
therefore require no inequality \(2C-I>u\).
\end{lemma}
\begin{proof}
We use \eqref{calc:208b} with \(D_0<3I\), so \(I/2<C<2I/3\),
\(A=I+C,\ V=D_0-I-3C\ge0,\ u=2A-D_0=I-C-V<I/2\).
Write \(p_R,Y_0\) for the relative trace and norm of
\(\beta\), and
\begin{equation*}
\fitmath{.987\linewidth}{p_*=p_R+\delta_R+\eta,\qquad
      \eta=-N_R d_R(1),\qquad v\eta=-2I .}
\end{equation*}
One can use \eqref{calc:142g} directly at this compact polynomial.
Indeed before adding \(\eta\), the relative label of
\eqref{calc:149b} is already ordinary at its genuine coefficient on
\begin{equation}\label{calc:216a}
\fitmath{.86\linewidth}{v y>(D_0-A)/2 .}
\end{equation}
This is early enough for \eqref{calc:141a} by \(C>I/2\).
Consequently no adaptation in \eqref{calc:140c} is necessary.

To prove this, work in \(R\)-orders with conductor-one
normalization. Write \(D'=2(D_0-I)\) for the relative
depth and \(J=2C\) for the trace gain. Thus \(D'\ge3J\)
and the two relative polynomials differ by a change of
trace \(\delta\) of order \(-2J\), with norm fixed.
Denote the coefficients by \(b,b_*\).
The range in \eqref{calc:216a} becomes order \(>(D'-J)/2\).
On ground units the central character and the ordinary
law of the quadratic character give exactly this
linearization. These units and the two odd lines generate
the group by parity. The target phase is multiplicative
there by the trace gain.

Below, the line \(1+z/b_*\) has scalar height
\(h<(D'+J)/2\le D'-J\). The arithmetic integral
at \(b+z\) has the untwisted shell. On orders
\(\ge(D'-J)/2\) only the ordinary scalar trace remains,
and translations above the same cutoff select this ideal.
The displacement of the endpoint norm has order
\(2D'-2J-h>h\). Thus the matched scalar comparison
identifies the two unit values, with equal linear phases
at \(2z\). Nonpositive heights follow directly as well.

Above, the line \(1+b_*/z\) has
\(h>D'+(D'-J)/2\ge D'+J\ge4J\).
Translations above \(h/2\) select orders
\(\ge h/2-J>(D'-J)/2\), where the arithmetic source
is ordinary. The shell is the pure scalar pullback.
Its ratio to the square of the scalar root is the
quadratic character at \(z\), by induction and \(h>4J\),
including the induction constant. This cancels the
outside determinant. For the norm displacement
\(X_z=\delta z/N(b+z)\) we have
\(v_R X_z=h-2J>h/2\) and \(z X_z\equiv\delta\)
through order zero by \(h-D'>J\). Thus its phase
cancels the trace change, as in \eqref{calc:201d}. The linear
phases agree since
\((2\delta\Tr b+\delta^2)/z\) has positive
order. This proves \eqref{calc:216a} by the signed scalar identities.

\proofstep{1}{Source norm and second-minor representatives}\hypertarget{proofstep:5055154}{} 

Write \(d_1\) for the raw representative of the second
minor, \(D'_{\rm rel}\) for the raw representative of
\(\psi_R(N_{D/R}x)\), and \(s_R=d_R(1)\).
We may and do take
\begin{equation}\label{calc:216b}
\fitmath{.86\linewidth}{d_1=D'_{\rm rel}+s_R,\qquad
  N_Dd_1\equiv N_R(\delta_R+\eta)\equiv h_2
                          \quad\text{to relative order }>2u .}
\end{equation}
Indeed on \(v x>-A/2\) both applications of \eqref{calc:130b}
are valid in the decomposition of \(E_2(x)\), since
\(v\Tr_{D/R}x>-(I-C)/2\).
The two summands have orders \(-I/2-C,-I\).
Their relative norms agree with \(-\delta_R,-\eta\)
to respective relative precisions \(C,I\), and the
mixed trace gains \(C\). Thus the outer norm gives
precision \(2C>2u\). In \(h_2\) the remaining mixed
term gains \(I-V=C+u>2u\).
The fourth adjoint \eqref{calc:194c} holds through allowance \(u\)
with \(K=\eta N_R\delta_R\), since \(2u<I,\ u<C\)
and \(2C>2u\).

For clarity, the squared line calculation of \eqref{calc:195a} in the proof of Proposition~\ref{calcs:D4.11}
holds with these choices whenever \(B>2\epsilon\).
Here \(\epsilon=u-g\ge0\). We use the external lines of
\eqref{calc:208b}, the weighted truncation \(2u<I\), and \eqref{calc:216b}.
On each repeated line the bounds in the proof of Proposition~\ref{calcs:D4.32}
hold also for \(\epsilon'\le u<I/2\). In particular
\(C-\lambda'-\epsilon'/2>0\) and
\((M'-A)/2-3\epsilon'/4>0\) by
\(\lambda'+\epsilon'\le u,\ M'\ge I+3C\).
The two margins \(3I/2-C-3\epsilon'/2+2\lambda'\)
and \(I+8X_0-h'=3I-2C-3\epsilon'+2\lambda'\)
are positive by \(C<2I/3\). The square-root substitution
of \eqref{calc:196a} over \(R\) gains \(2I\), and
\(2C+\epsilon'<2I\), so it gives the required
precision of the norm of the second-minor representative.
These supply the repeated endpoint proof and transfer
without the former bound \(2C-I>u\).
\end{proof}

\begin{proposition}[Dominating scalars after two trace changes]\label{calcs:D4.40}
In the setting of \eqref{calc:216a}--\eqref{calc:216b},
with \(D_0<3I\), the signed comparison holds for every
dominating scalar satisfying
\begin{equation}\label{calc:216c}
\fitmath{.86\linewidth}{M=h>\max(D_0,t),\quad B<I,\quad B>2\epsilon,
       \qquad \epsilon=2A-M=u-g,\quad g=M-D_0 .}
\end{equation}
The assertion includes the external range \(\epsilon<0\).
\end{proposition}
\begin{proof}
For \(\epsilon<0\) use the external calculation of
\eqref{calc:192a} with the source transfer of \eqref{calc:208b}.
Indeed \(M>2A>3I\), and the centre and residual
bounds of \eqref{calc:192a} use \(3C+V+g>2I,\ g>u\).
The compact unit has order \(M-2B>I\) and the extra
polynomial terms from \eqref{calc:208b} have orders \(>2B,M/2\).
We therefore assume \(\epsilon\ge0\).

Put \(d=q+c,\ n_d=N_Hd,\ J_d=P(0)+n_d^2,\ z_E=\beta+d,\)
\(Q=N_{E/D}z_E,\ w=N_{E/D}r_d\in R,\ z_D=\beta+w\).
We use the two scalar endpoints at \(q\) as divisor
as in \eqref{calc:197a}. Write
\begin{equation*}
\fitmath{.987\linewidth}{r=B/2=2\ell,\quad W=A+\ell,\quad \Gamma=I-B/2,\quad
 m=M-A,\quad P_1=M-2B,\quad
 \rho=\epsilon-2(I-B)=2C-P_1,\quad R_1=I-P_1 .}
\end{equation*}
We have \(P_1>B>2\epsilon,\ M>4C,\ r>\epsilon\),
and \(R_1<\rho\le\epsilon<I/2\).

\proofstep{1}{The centre and the fourth term}\hypertarget{proofstep:5058535}{} 

We use \eqref{calc:192c}, \eqref{calc:197c} with
\begin{equation*}
\fitmath{.987\linewidth}{X=(I-\epsilon)/2,\quad Y=(M-W)/2,\quad
 V_0=(m-r)/2=X+(C-r)/2,\qquad x_b=x_*-x_a.}
\end{equation*}
Here \(x_a=d_1r_d/z_E\) with \(r_d\in RH\) by \eqref{calc:127d}.
Thus \(v x_b\ge V_0\). The two second-minor bounds
at \(x_a,x_b\) are respectively \(M-2C>M/2\)
and \((M-\rho)/2\). Their polar is above \(M/2\)
since \(C>\rho\). At \(Y\) use
\(2Y+\Gamma=(M-\rho+r)/2>M/2\).
The estimates of \eqref{calc:192g} now apply on the centre and
the residual lattice. The first trace uses \eqref{calc:148d},
the source reaches \eqref{calc:192a} by \(g>0\), and its norm
is ordinary by \(2X-(M-A)/2=(V+g)/2>0\).
For the high terms use
\begin{equation*}
\fitmath{.987\linewidth}{5X+W-M=3I/2-C-3\epsilon/2+\ell>0,\quad
 6X+I-M=2(V+g)>0,\quad
 8X+B-M=2(V+g)+B-\epsilon>0 .}
\end{equation*}
The fourth term is killed on the residual ideal by
\(4Y+B-M=r-\epsilon>0\).
Thus the two translations give the quotient at the
centre, with the full character of the fourth term.
The cubic comparison uses the gain \((C-r)/2\)
against the requirement \((C-r-V-g)/2\), and \eqref{calc:125c}
at precision \(I\) since \(D_0>4C\).

The fourth gain needed above \(4X\) is
\(2C-B+\epsilon=A-B-V-g\). The odd and mixed
second terms gain \(W-B, A-B\), and the norm of
\(r_d\) gains \(2\Gamma\). Only the pure error remains.
For the ordinary ratio argument in \eqref{calc:197a} use
\begin{equation*}
\fitmath{.987\linewidth}{v(T_4(x_*)-\mathcal X_d)
   \ge \min(4X+\epsilon,4V_0)>M/2,
                \qquad 4V_0=M-B-\epsilon .}
\end{equation*}
Indeed use \eqref{calc:216b}, the odd coefficient bounds and
\(P_1>2\epsilon\). Dropping the denominator costs
nothing by \(8X+\epsilon>M,\ 4X+4V_0>M-B\),
using the trace gain \(B\) of \(H/F\).

Test \eqref{calc:127b} on \(v y\ge m/2-\epsilon/4\).
The substitution gains \(I-C>\epsilon/2\),
and both trace norms vanish by
\(A+r-2B=A-3B/2>\epsilon/2\).
The trace to \(D\) reaches \eqref{calc:131f} by \(r>\epsilon\).
Thus for \(\Delta\) representing the norm at \(z_D\)
we get \(v(x_b-\Delta/z_E)>V_0+\epsilon/4\).
In \eqref{calc:194g} the relative precision \(\ell>\epsilon/2\)
is raised by the quartic norm to \(>2\epsilon\),
using \(I>2\epsilon\).
The test of \eqref{calc:194h} still works on
\(v y\ge(B-\epsilon)/2\) by
\(2A>3B+\epsilon,\ A>B+\epsilon\).
We use \eqref{calc:216b} for \(d(\alpha)=d_1r_\alpha\), with
\(r_\alpha\in R\), and \eqref{calc:194c} for the fourth
adjoint. The norm denominators are those of \eqref{calc:197b}
by \(I,B>2\epsilon\) and \eqref{calc:127d}.
Thus the pure fourth term together with the even
projection gives exactly the repeated-line phase
\(\psi_F(K n_d/J_d)\).

\proofstep{2}{A relative calculation of the odd phase}\hypertarget{proofstep:5061277}{} 

Only \(qN_H T_2(x_b)\) can contribute from the second
minor by the preceding bounds and \(B>\rho\).
When \(\rho<0\) this is trivial. Otherwise write
\begin{equation*}
\fitmath{.987\linewidth}{w_q=d_H(q),\quad r_w=r_{w_q}\in RH,\quad
 b_w=N_{E/D}r_w\in R,\quad
 x=z_D b_w/Q,\qquad v x=P_1/2 .}
\end{equation*}
We claim
\begin{equation}\label{calc:216d}
\fitmath{.86\linewidth}{\psi_F(qN_H T_2(x_b))=\psi_D(d_1^2 x).}
\end{equation}
Apply \eqref{calc:130b} since \(M-\rho>M-B\). Replace
\(w_q T_2(x_b)\) by \(T_2(r_w x_b)\) with margin
\(M/2-3B/2+I-C>0\) by \eqref{calc:127d}.
In \eqref{calc:148h} the two norm margins are
\(M/2-3B/2,\ M/2+A-3B\), both positive.
The trace reaches \eqref{calc:131f}, giving
\(\psi_E(d_1r_w x_b)\). The argument
\(d_1 r_w/z_E\) has order \(m/2-\rho/4\),
on the closed test just used for \(\Delta\).
Its norm evaluation gives \eqref{calc:216d}.

Both \(b_w^2,N_R b_w\) agree with \(\alpha q\)
up to sign to precision \(\ge B\), since
\(N_R b_w=N_H N_{RH/H}r_w\), the inner precision
\(\Gamma\) becomes at least \(I\) and \eqref{calc:130c}
gives \(B\). Likewise \(w^2\) agrees with
\(n_d\) to precision \(I\).

\proofstep{3}{Two adjunctions for the odd phase}\hypertarget{proofstep:5062469}{} We give the common calculation of the odd phase for \eqref{calc:216a} and \eqref{calc:220a}. 

We can now use the two adjunctions of \eqref{calc:219a} directly.
Indeed \(Q/z_D^2\) agrees with one through relative
order at least \(B\) by the test trace bound and
\(e\ge I>B\). The mixed quartic terms in \(N_D z_D\)
gain at least \(I\), so \(N_D z_D\) agrees with \(J_d\)
to relative order \(I\). Thus
\begin{equation*}
\fitmath{.987\linewidth}{N_D x\equiv (\alpha q)^2/J_d
                 \quad\text{to relative order }>2\rho}
\end{equation*}
by \(N_D b_w=(N_R b_w)^2,\ B>2\epsilon\).
Since \(v(d_1^2x)\ge-A-\rho/2\), \eqref{calc:194c} at one gives
\begin{equation*}
\fitmath{.987\linewidth}{\psi_D(d_1^2x)
       =\psi_F\left(\frac{C_2^2(\alpha q)^2}{KJ_d}\right).}
\end{equation*}
The deficit is at most \(2\rho\). If \(\rho<0\)
this last expression is already one. In both cases
\(v(K\alpha q/J_d)=P_1-2\epsilon>0\). Hence the
answer is exactly \eqref{calc:219a}.

On the compact side the scaled projection of \eqref{calc:197f}
uses the odd coefficients of \eqref{calc:208b} since
\(B>2\epsilon\). The test steps of \eqref{calc:154b} use
\(A>B,\ M>3B\), and its unit has order \(P_1\).
If \(t>4B\) the common test coefficient suffices,
since \(P_1>M/2>I\). Otherwise include the full
discrepancy of \eqref{calc:142g}. The identity proved in \eqref{calc:219a}
below treats both cases and is independent of \eqref{calc:216c}.
Together with the even phase and the two scalar
endpoints this proves \eqref{calc:216c} by \eqref{calc:197a}.
\end{proof}

\begin{proposition}[Smaller test breaks without a dominating scalar]\label{calcs:D4.41}
In the displaced strict-pair setting of \eqref{calc:208b}
and \eqref{calc:214a}, assume \(D_0<3I\) and
\(I/2<f<2I/3\). Put \(g=|D_0-t|\) and
\(\epsilon=2(I+f)-D_0-g\). The signed comparison holds when
\begin{equation}\label{calc:217a}
\fitmath{.86\linewidth}{q=0,\quad B<I,\quad B>2\epsilon .}
\end{equation}
This includes \(\epsilon<0\) and the upper endpoint \(M=t=3B\).
\end{proposition}
\begin{proof}
Use the least arithmetic breaks and write
\(A=I+f,\ D_0=I+3f+V,\ u=2A-D_0=I-f-V\).
Put \(M=\max(D_0,t)\), \(\sigma=M-D_0\), \(\lambda=M-t\),
and \(v_0=2A-M\). Then \(g=\sigma+\lambda\) and
\(\epsilon=u-g=v_0-\lambda\).

We use the scalar computation of \eqref{calc:208b}, Proposition~\ref{calcs:D4.32} with
\(C_2=N_Dd_1,\ K=N_D\rho_1\) from \eqref{calc:214a}.
For \(\epsilon<0\) the list uses only the external lines.
Otherwise use \eqref{calc:195a} through weight \(2u<I\).
On each repeated line the proof of Proposition~\ref{calcs:D4.32} uses
\(\lambda'+\epsilon'\le u<f\),
\(2I-\epsilon'>h'/2\) and \(I+8X_0>h'\).
They hold here since
\begin{equation*}
\fitmath{.987\linewidth}{5X_0+A-h'=3I/2-f-3\epsilon'/2+2\lambda'>0,\quad
  6X_0+I-h'=2(V+g'+\lambda')>0,\quad
  I+8X_0-h'=3I-2f-3\epsilon'+2\lambda'>0 .}
\end{equation*}
These follow directly from \(\epsilon'\le u\le I-f\).
Thus \eqref{calc:214a} and \eqref{calc:194c} supply the two norm precisions
needed for Proposition~\ref{calcs:D4.11}. The only extra list phase is
\begin{equation*}
\fitmath{.987\linewidth}{\psi_F(K n/J_d),\qquad J_d=P(0)+n^2,
                                    \quad n=N_Hc .}
\end{equation*}
The derivative transfer is \eqref{calc:195a}, with \(2f+2V>I\).

For the compact unit \(V_*=\alpha\gamma/Q(\gamma)\)
when \(t<4B\), put \(a_0=I-B>0\). We have
\(v V_*=M-2B+\sigma>5I/6\) and
\(2v V_*>D_0-I\) by \(M\ge3B\).
We use \eqref{calc:142g} on this unit by \eqref{calc:216a} at the displayed
compact polynomial with no preliminary adaptation.
In the power basis the constant and quadratic
coefficients vanish to the required precision by replacing \(1/Q(\gamma)\) by
\((\gamma^2+n)/J_d\) with relative gain \(B\).
Indeed \(vV_*+B>I\), so the error is killed.
The source unit is therefore ordinary, and \eqref{calc:154a}
applies as in \eqref{calc:212a} since \(A>B\).
For the displacement \(X_c=\mathcal H(-c)/P(-c)\)
the even part has order \(\ge2I-2\epsilon\), and
the odd part has order \(\ge2I-\epsilon\).
Both exceed \((t-B)/2\) by \(B>2\epsilon,\ I-f>\epsilon\).
Thus the ordinary test gives the full linear phase
of \eqref{calc:170e}. Its constant projection under \(\kappa\)
gives only \(\psi_F(\alpha C_2 n/J_d)\), since
the even term needs precision \(2(\epsilon-a_0)<B\),
and the odd part gains a further \(B\) on projecting,
as in \eqref{calc:213d}. For \(t>4B\) use the common coefficient.

\proofstep{1}{Centre and pure fourth norm}\hypertarget{proofstep:5067089}{} 

We use \eqref{calc:192c} with
\begin{equation*}
\fitmath{.987\linewidth}{\ell=B/4,\quad W=A+\ell,\quad\Gamma=I-B/2,\quad
 p'=f-B/2,\quad X=(I-v_0)/2,\quad
 V_0=X+p'/2,\quad Y=(M-W)/2 .}
\end{equation*}
The test of \eqref{calc:127b} through \eqref{calc:192c} gives
\(v x_a\ge X+\lambda/2,\ v x_b\ge V_0\)
for \(x_a=d_1r_c/z_E,\ x_b=x_*-x_a,\ z_E=\beta+c\).
Indeed the omitted test representative after division by
\(z_E\) has order \(M-B-t/2\), exceeding \(V_0\) by
\((2f-I+3a_0)/4+\lambda/2\).
Set \(X'=X+\min(\lambda,p')/2\).
Then \(X'+\ell\) reaches \eqref{calc:192a}'s source cutoff \(L_s\),
and \(2X'>(M-A)/2\) since \(V+\sigma+\min(\lambda,p')>0\).
The test trace and minor bounds of \eqref{calc:192c} persist since the second minor has order \(\ge M-A>(t-B)/2\),
and \(8X'>t-B\) by
\begin{equation*}
\fitmath{.987\linewidth}{2(I-f)+B>3\epsilon,\qquad
          2f+2a_0+B+\lambda>3v_0 .}
\end{equation*}
The latter uses \(v_0\le I-f<I/2\).
The remaining denominator estimates are
\(4X+2W-A>M,\ 4X+2W-B>M,\ 5X+W>M,\ 6X+I>M\),
by \(v_0\le I-f\) and \(V+\sigma\ge0\),
using \(X'\) instead of \(X\) at equality in the last.
On the residual ideal
\(3Y+W>M,\ 4Y+B-t=B/2-\epsilon>0\).
Thus the integral quotient is given by \eqref{calc:126c} at the centre.

The cube comparison of \eqref{calc:192a} uses the gain
\(p'/2\) in the centre against the required gain
\((p'-V-\sigma)/2\); in case of equality
both arguments gain positively by \(\lambda>0\).
The square substitution gains \(\Gamma>p'/2\),
and the projection of \eqref{calc:125c} uses only \(D_0+I>4f+I\).
For the fourth norm the required gain above \(4X\)
is \(2f-B+\epsilon\).
The mixed terms gain \(W-B,\ \Gamma+p'=A-B\),
both strictly sufficient by \(V+g>0\).
The norm substitution for \(r_c\) gains \(2\Gamma=2I-B\),
also sufficient. This gives exactly the \(C_2\)-term
of \eqref{calc:167c}, leaving only
\(\psi_H(-cT_4(x_b)).\)
For \(\epsilon<0\) it is killed by
\(4V_0=t-B-\epsilon\), as are both ground phases.

For \(\epsilon\ge0\), repeat \eqref{calc:213f} with \(d_1\)
of \eqref{calc:214b}, \(r_\alpha\in R\) from \eqref{calc:130b} and
\(\rho_\alpha\) from \eqref{calc:194c}, giving
\begin{equation*}
\fitmath{.987\linewidth}{N_{E/D}x_b\equiv -(d_1r_\alpha+\rho_\alpha)/z_D
                        \pmod{v>2V_0+\epsilon/2}.}
\end{equation*}
Indeed the substitution margin in the closed test
is \(I-f-\epsilon/2>0\), and the trace and relative
norm precisions use \(B>2\epsilon\).
The second-minor scaling in the test of \(\kappa_D\)
gains \(2I\) by \eqref{calc:196a}, with \(B+\epsilon< A\).
Its third increment is killed since
\(A+3(B-\epsilon)/2>2B\).
The combined \(\alpha\)-terms gain
\((2f-I+3a_0)/2+\sigma>\epsilon/2\)
above \(2V_0\). Indeed \(M\ge3B\) gives the weak
inequality and equality requires \(M=t=3B\),
when \(\sigma>0\).
The same outer norm and \eqref{calc:130b} at one now give
\begin{equation*}
\fitmath{.987\linewidth}{\psi_H(-cT_4(x_b))=
             \psi_F(-n(K+\alpha C_2)/J_d)}
\end{equation*}
as in \eqref{calc:213g}, since \(I>2\epsilon,\ 2f>2\epsilon\).
These are exactly the repeated lines and constant
projection. This proves \eqref{calc:217a}.
\end{proof}

\subsection{Coincident breaks and the fourth norm}

\begin{proposition}[Equal first and test breaks after two trace changes]\label{calcs:D4.42}
In the twice-shifted setting of
\eqref{calc:216a}--\eqref{calc:216b}, the signed comparison
holds for every scalar translate when \(B=I\). This includes
the scalar-free endpoint \(M=t=3I\).
\end{proposition}
\begin{proof}
We use \eqref{calc:216a}--\eqref{calc:216b}, writing \(C=l/4\) again, and take \(B=I\). Then
\begin{equation*}
\fitmath{.987\linewidth}{M\ge t\ge3I>D_0,\qquad g=M-D_0>0,\qquad
           \epsilon=2A-M\le2C-I<I/3 .}
\end{equation*}
For \(M>3I\) the compact increment has order at least \(M-2I>I\).
The terms introduced by \(\eta\) in \eqref{calc:208b} have order
\(>2I,M/2\) at the test, and the scalar second minor
is killed by \(M+I>4B\). For \(\epsilon<0\) use
the external list and \eqref{calc:192a}, with the strict centre bounds
from \(3C+V+g>2I\). Otherwise use the repeated list
of \eqref{calc:216b}. The joint calculations Proposition~\ref{calcs:D4.11}, \eqref{calc:197a} now require
only the allowance \(\epsilon\), with
\begin{equation*}
\fitmath{.987\linewidth}{3\epsilon<I,\qquad 2\epsilon<C,\qquad
                     2C-I>\epsilon .}
\end{equation*}
Indeed \(X=(I-\epsilon)/2=(C+V+g)/2\) reaches the
source group of \eqref{calc:192a} by rounding. The second-minor
substitution and the two norm margins of \eqref{calc:197d} use
\(2C-I>\epsilon\) and \(r\le I/2\).
The two norm conversions use \(2\epsilon<I\), and
\(N_D d_1\equiv N_R\delta_R\) through relative order
\(2\epsilon\) by \eqref{calc:216b} since \(4C-2I>2\epsilon\).
In the fourth norm the change from the trace representative
of \eqref{calc:192c} gains \(4C-2I>2C-I+\epsilon\).
In \eqref{calc:194g} when \(d_*=\epsilon+2r-I\ge0\)
we have \(r>\epsilon\), and
\(2(C+r-I)>d_*\), as required.
This proves the assertion at \(M>3I\).

\proofstep{1}{The endpoint \(M=t=3I\)}\hypertarget{proofstep:5072077}{} Now suppose \(M=t=3I\). 

Now \(q=0,\ d=c,\ \epsilon=2C-I>0\). Write
\begin{equation*}
\fitmath{.987\linewidth}{0\le r=2\ell\le I/2,\qquad \Gamma=r,\qquad
  X=I-C,\quad m=M-A,\quad Y=(m-\ell)/2,\quad
  V_0=(m-r)/2,\qquad d_*=2(C+r-I).}
\end{equation*}
Thus \(4V_0=2I-d_*\), and \(d_*\) can have either sign.
At \(r<I/2\) use \(r_c\in D\) as in \eqref{calc:127f}. At
\(r=I/2\) use \(r_c\in RH\) by \eqref{calc:127d}, since then
the gain of \(RH/H\) is \(I/2\). This latter choice
gives substitution gain \(I\).
In both cases \(N_{E/H} r_c\) agrees with \(c^2\)
to relative precision at least \(C>2\epsilon\).

Write \(s_H=d_H(1),\ z_E=\beta+c\) and
\begin{equation*}
\fitmath{.987\linewidth}{x_a=d_1r_c/z_E,\qquad G=-s_Hr_c,\qquad
     x_b=x_*-x_a,\qquad v(G/z_E)=I/2 .}
\end{equation*}
As in \eqref{calc:192c}, \(v(x_b-G/z_E)\ge V_0\), and
\(v T_2(x_*)\ge m\). For the latter the minor
at \(x_a+G/z_E\) gains \(I\) by the product bound,
with \eqref{calc:127d} when \(r=I/2\). The pure error gains
\(C-r+\Gamma=C\), and the polar gains \(W-I\ge C\).
Thus the test second increment is ordinary. The estimates
of \eqref{calc:192g} use \(8X+B>M,\ 2X>(M-A)/2\) and
\(4Y+B-M=I-r-\epsilon>0\). The centre cube permits
the substitution of \(x_a+G/z_E\) by \(V+g>0\).
Its phase is one by the product trace gain \(A+I\)
when \(r_c\in D\), and by \(A+r\) at \(r=I/2\),
where \(3X+A+r-M=3I/2-2C>0\). The latter gain
comes by tracing the \(D\)-factor to \(R\) first.
The list cube is also one by \eqref{calc:125c} with precision
\(I\), since \(D_0>4C\).

The required fourth gain over \(4X\) is \(2\epsilon<C\).
In expanding about \(x_a+G/z_E\), the odd and mixed
second terms gain at least \(W-I,C-r+\Gamma\).
The same applies to expansion about \(G/z_E\) alone.
Inside \((d_1-s_H)r_c/z_E\) factor the common multiplier.
The mixed terms of the quartic norm of \(d_1-s_H\)
gain \(I\), even if \(r=0\). Hence
\(T_4(x_*)\equiv T_4(x_a)+T_4(x_b)\pmod{v>2I}.\)
The first term agrees with the norm on the scalar list.

\proofstep{2}{Two trace contributions to the centre norm}\hypertarget{proofstep:5074091}{} 

Put \(w=N_{E/D}r_c,\ z_D=\beta+w\) and take the
raw coefficient \(a'\) of \(\kappa_D\), with zero
coefficient for \(r=0\). We claim
\begin{equation}\label{calc:217b}
\fitmath{.86\linewidth}{N_{E/D}x_b\equiv-(a'+\alpha)/z_D\pmod{v>I}.}
\end{equation}
If \(d_*<0\), then \(V_0>I/2\) and
\(v(a'/z_D)\ge 2V_0>I\). Thus only \(G/z_E\)
remains, also in the split case. Its norm gives
\(-\alpha/z_D\) through this order by \eqref{calc:130c}, since
\(w/c,\ z_E/c,\ z_D/c\) are principal.

For \(d_*\ge0\) use the closed test at
\(v y\ge m/2-d_*/4>Y\) as in \eqref{calc:209b}.
Indeed \(r>d_*\) by \(d_*\le\epsilon<I/3\)
and \(r\ge I-C>I/3\). For the substitution at
\(r<I/2\) both entries
\(r+\min(C,I-r),2C-r\) in \eqref{calc:127g} exceed
\(C+d_*/2=2C+r-I\). At \(r=I/2\) use
\(I>2C-I/2\). The trace to \(D\) reaches \eqref{calc:131f}
and \(vT_1(r_c y)\ge0\), giving exactly the retained
term \(G\). Thus for the norm representative \(\Delta\)
at \(z_D\), closed-ideal duality yields
\(v(x_b-(\Delta+G)/z_E)>V_0+d_*/4=I/2 .\)
The relative mixed traces gain \(\ell>d_*/2\).
The norm of \(\Delta\) gives \(-a'z_D\) to
relative precision \(\ell\), and
\(N_{E/D}z_E\) agrees with \(z_D^2\) to that
precision by \eqref{calc:127d} or \eqref{calc:127f}. This proves \eqref{calc:217b}.

On \(v y\ge I-C=(B-\epsilon)/2>\ell\) the
trace in the test of \eqref{calc:194h} has order at least
\(2I\). The second and fourth terms are ordinary,
and the third is killed. Hence
\(v(a'-\alpha-d(\alpha)-\rho_\alpha)>-2I .\)
The two copies of \(\alpha\) in \eqref{calc:217b} cancel.
The remaining summands after division by \(z_D\)
have order \(\ge I-\epsilon/2\), so the quartic norm
determines their sum through order \(4I\), with all
mixed terms killed by \(I>2\epsilon\).
By \eqref{calc:216b}, \eqref{calc:194c} and the two denominator precisions of
\eqref{calc:197b} this gives
\begin{equation*}
\fitmath{.987\linewidth}{N_{E/F}x_b\equiv
             (\alpha^2 h_2+K\alpha)/(P(0)+n^2)
                                      \pmod{v>4I}.}
\end{equation*}
In particular \(v(cT_4(x_b))\ge-I-\epsilon\).
Apply \eqref{calc:130b} at one as in \eqref{calc:194g} to get exactly
the phase of the even projection and repeated lines
in \eqref{calc:209b}. The odd projection is killed by its trace
gain, and the compact unit has order
\(I+(M-D_0)>I\). The signed comparison at this
endpoint follows by \eqref{calc:170e}.
\end{proof}

\begin{proposition}[The fourth norm in the intermediate test interval]\label{calcs:D4.43}\label{calc:218}
In either displaced tower family of \eqref{calc:218a}, put
\(g=|D_0-k_d|>0\) and \(\epsilon=u-g\).
The fourth-norm adjoint and its correction are
\eqref{calc:218b}--\eqref{calc:218c}, both without a scalar
and with a dominating scalar. Without a dominating scalar,
the signed comparison follows throughout
\[
 I-\epsilon\le B\le2\epsilon.
\]
The additional scalar norm terms in the dominating case are
treated separately in \eqref{calc:220a}--\eqref{calc:220e}.
\end{proposition}
\begin{proof}
We treat the strict and equidistant towers together. Write
\(f=l/4\) in the strict case and \(f=I/2\) in the
equidistant one, with \(A=I+f,\ D_0=2A-u=I+3f+V<3I\).
Thus \(0<u<I/2,\ u+V=I-f\). Take \(d=c+q\), where
\(q=0\) or the scalar dominates both original depths.
We use
\begin{equation}\label{calc:218a}
\fitmath{.86\linewidth}{\begin{gathered}
 k_d=-v d,\quad M=\max(k_d,D_0),\quad
 \lambda=M-k_d,\quad g=|D_0-k_d|>0,\quad
 \epsilon=u-g,\quad k_d=2A-\epsilon-2\lambda,\\
       I-\epsilon\le B\le2\epsilon,\qquad
       k_d\ge t\ge3B,\qquad b=B-I+\epsilon .
 \end{gathered}}
\end{equation}
In particular \(B>\epsilon,\ 2\epsilon<I,\ B<I,\ f>B/2\),
\(B>2b\), and
\begin{equation*}
\fitmath{.987\linewidth}{A-3B/2\ge\epsilon/2+\lambda,
       \qquad I-f\ge u>\epsilon .}
\end{equation*}
As in \eqref{calc:196a} we have \(r=B/2,\ \ell=B/4,\  W=A+\ell,\ \Gamma=I-B/2\). Set
\begin{equation*}
\fitmath{.987\linewidth}{P_0=P(0),\quad n_d=N_Hd,\quad J_d=P_0+n_d^2,\quad
   \mathcal V(n_d)=n_d/J_d,\quad m=M-A .}
\end{equation*}
We use the adjoints \eqref{calc:194c} at allowance \(\epsilon\),
with \(vK=-4A\). In the equidistant case they are
\(\rho_z=D_4 b_z,\ K=C_4\) by \eqref{calc:144b}--\eqref{calc:144c}.
Write \(d_1\) for the second-minor representative and
\(C_2=N_Dd_1\). In the equidistant case these are
\(D_2,C_2\). In all cases \(v d_1\ge-f-I/2\).

\proofstep{1}{The exact trace difference in the fourth-norm adjoint}\hypertarget{proofstep:5078473}{} 

On \(v y\ge Y_-=m/2-B/4\) one has
\begin{equation*}
\fitmath{.987\linewidth}{\psi_H(dT_4(y))=\psi_E(\Xi y),\qquad
 v\Xi=-A-k_d/4 .}
\end{equation*}
Choose \(\zeta\) of trace one over \(D\) and order
\(-\ell\). Set
\begin{equation*}
\fitmath{.987\linewidth}{b_\zeta=N_{E/D}\zeta,\quad V_\zeta=T_4(\zeta),\quad
      U=\bar V_\zeta-V_\zeta=1-T_1(\zeta)+T_2(\zeta)-T_3(\zeta).}
\end{equation*}
Then
\begin{equation}\label{calc:218b}
\fitmath{.86\linewidth}{N_{E/F}\Xi\equiv K^2 n_d U^2
                   \quad\text{to relative order }>2\epsilon .}
\end{equation}
In fact repeat the trace-one decomposition of \eqref{calc:196d}
with \(p=\Tr_H d,\ p'=\Tr_H(dV_\zeta)\)
and \(\Xi=(1-\zeta)\rho_p+\rho_{p'}\).
Here \(4Y_-=k_d-\epsilon-B\). The mixed fourth terms
are killed by \(\Gamma,W-B>\epsilon\). The two domains
of \eqref{calc:194c} hold by \(v p\ge-k_d+B,\ v p'\ge-k_d\)
and the extra \(\ell\) in the second coordinate.
The two doubled terms in the pairing are killed by
\(v(2)\ge I>(B+\epsilon)/2\) since their orders after tracing
are at least \(I-(B+\epsilon)/2\).
On taking the relative norm, all three summands have
order \(\ge-2A-k_d/2\). The quartic norm therefore adds
through relative precision \(2\epsilon<I\).

Put \(s_\zeta=\Tr_H V_\zeta\). We have
\(v(s_\zeta-1)\ge I-B\), since the three minor orders
are at least \(A-B,I-B,A-3B/2\), and
\(v(2V_\zeta)\ge I-B\). Hence the replacement of
\(pp'\) by \(-s_\zeta pp'\) still gains \(I\)
over \(-2k_d\). The exact identity used in \eqref{calc:196d}
now gives
\begin{equation*}
\fitmath{.987\linewidth}{p^2N_H V_\zeta-s_\zeta pp'+(p')^2
         =n_d(4N_HV_\zeta-s_\zeta^2)=-n_d U^2 .}
\end{equation*}
This proves \eqref{calc:218b}, including its valuation as \(U\) is a unit.

\proofstep{2}{Evaluating the combined norm and trace correction}\hypertarget{proofstep:5080319}{} 

Put \(z_E=\beta+d,\ z_D=\beta+N_{E/D}r_d,\ \delta=\Xi/z_E\).
Here and below \(r_d\in RH\) is from \eqref{calc:127d}. Then
\begin{equation}\label{calc:218c}
\fitmath{.86\linewidth}{{\psi_D(z_D N_{E/D}\delta)\,
 \psi_E\big((d_H(q)-d_H(1)r_d)\delta\big)
   =\psi_F\big((K+\alpha C_2)\mathcal V(n_d)\big).
 }}
\end{equation}
In particular this identity is independent of the scalar
second minor. Take \(d_H(0)=0\).
We have \(v\delta=m/2-\epsilon/4\), and the first
factor converts by \eqref{calc:194c} at one as in \eqref{calc:196h} to
\begin{equation*}
\fitmath{.987\linewidth}{\psi_F(LU^2),\qquad L=K\mathcal V(n_d),\quad vL=-2\epsilon .}
\end{equation*}
Indeed \(v(z_DN_{E/D}\delta)=-A-\epsilon/2\).
The two denominator norms agree with \(J_d,J_d^2\)
to relative order \(>2\epsilon\) by \eqref{calc:139c}, \eqref{calc:127d},
using \(I,2\Gamma,2B>2\epsilon\). For the second
one note that \(d^4\) agrees with \(n_d^2\) to relative
order at least \(2B\).

Write \(x=T_2(\zeta)-T_3(\zeta)\).
Then \(v x\ge I-B,\ vT_1(\zeta)\ge A-B>\epsilon\).
Also \(\Tr_H x=-2+\Tr_H T_1(\zeta)\)
has order \(\ge I\), since \(U\) has trace zero.
Thus \(U^2\equiv1+N_Hx\) through order \(2\epsilon\).
We use \(w=d_H(L)\), of order \(-B-\epsilon\);
\eqref{calc:130b} applies since \(I-B>\epsilon-B/2\).
Choose \(r_w\in RH\) by \eqref{calc:127d} and write
\(b_w=N_{E/D}r_w\). The substitution of
\(T_2(r_w\zeta)\) for \(wT_2(\zeta)\) in \(\psi_H\)
has margin
\begin{equation*}
\fitmath{.987\linewidth}{2\Gamma-B/2-\epsilon
              =2I-3B/2-\epsilon>0 .}
\end{equation*}
For \(y=\Tr_{E/D}(r_w\zeta)\)
we have \(v y\ge-(B+\epsilon)/2>-A/2\).
Thus \eqref{calc:148h} gives
\begin{equation*}
\fitmath{.987\linewidth}{\psi_H(wx)=\psi_D(d_1y+b_w b_\zeta)\,
   \psi_F(-N_H T_1(r_w\zeta))\,
   \psi_E(-wV_\zeta/\zeta).}
\end{equation*}
The first norm and the last term cancel. Indeed
\(b_w\) agrees with \(w\) relatively to order \(B/2\)
by the square precision \(\Gamma\) and the gain \(B/2\)
from \(RH\) to \(R\). Also \(V_\zeta\) and \(b_\zeta^2\)
agree to this precision since their squares both agree with
\(N_{E/F}\zeta\) to relative order at least \(B\),
using the quadratic gain \(B\) and the quartic gain \(I\).
The replacement in \(\psi_E\) has margin
\(A-3B/2-\epsilon+B/2>0\), and
\(\Tr_{E/D}(b_\zeta^2/\zeta)=b_\zeta\).

For the first linear term,
\(v(d_1y)\ge-A-b/2\). Relative to the order
\(-(B+\epsilon)/2\), the trace \(y\) agrees with
\(r_w\) to order \(B/4\) by \(\Tr_{E/D}\zeta=1\)
and the gain \(B/2\) on \(r_w\) from \(RH\) to \(R\).
Thus \(N_Dy\) agrees with \(w^2\), hence with
\(-\alpha L\), to relative order at least \(B\).
Here one takes fourth powers and uses \eqref{calc:139c}, \eqref{calc:130c}.
Since \(B>2b\), \eqref{calc:194c} gives
\(\psi_D(d_1y)=\psi_F(\alpha C_2\mathcal V(n_d)).\)
All sign changes in these ground arguments cost \(v(2)>2\epsilon\).

The remaining trace has order
\(vT_1(r_w\zeta)\ge A-3B/2-\epsilon/2\ge0 .\)
Likewise \(vT_1(r_d\delta)\ge(A-3B/2-\epsilon/2+\lambda)/2\).
For \(q\ne0\), \(T_1(\delta)\) has order strictly
above \(M/2\) by \(M>3B\). Thus both remaining
phases vanish except possibly at \(k_d=t=3B,\ \lambda=0\);
there \(q=0\) and \(M=t>D_0\).

At this endpoint both signs are \(\psi_F(\alpha^3/n_d)\).
For the first put \(s_H=d_H(1)\). The exponent of the
trace norm is represented by
\(y'=\Tr_{E/D}(s_Hr_w\zeta)\), of order
\(\ge-A\), by \eqref{calc:130b}. As in the calculation of \(N_Dy\),
\(N_D y'\) agrees with \(\alpha^3 L\) to positive
relative order, since \(s_H^4\) agrees with \(\alpha^2\).
Apply \eqref{calc:194c} at one and use \(J_d\sim n_d^2\).
For the other sign apply \eqref{calc:218b}'s defining additive law
to \(s_Hr_d/z_E\), of order \(Y_-+\epsilon/4\).
It gives
\begin{equation*}
\fitmath{.987\linewidth}{\psi_E(s_Hr_d\delta)
    =\psi_H\big(c T_4(s_Hr_d/z_E)\big)
    =\psi_H(\alpha^2/c)=\psi_F(\alpha^3/n_d).}
\end{equation*}
The second equality uses positive relative precision
at order \(-B\) by \eqref{calc:127d}, \eqref{calc:130b} and the strict
depth gap. The last uses \eqref{calc:130b} at one.
This proves \eqref{calc:218c}.

\proofstep{3}{The comparison without a dominating scalar}\hypertarget{proofstep:5084557}{} 

Take \(q=0\) in \eqref{calc:218a}. We use \eqref{calc:218b} and put
\(Y_+=m/2,\qquad X=(I-\epsilon)/2,\qquad x_a=d_1r_c/z_E .\)
Thus \(v x_a\ge X,\ Y_- - X=(f-\lambda)/2-B/4>0\)
by \(\lambda+\epsilon\le u<f\) and \(B\le2\epsilon\).
The following residual calculation works on both towers.
The source has the quadratic part \(Q_\theta^0\) plus
the cube on this range by the same true-midpoint argument
as in \eqref{calc:192a} or \eqref{calc:144e} since
\(X=(f+V+g)/2>(f+V)/2\).
On \(v y\ge Y_-\) the centred formal Gaussian is
\begin{equation}\label{calc:218d}
\fitmath{.86\linewidth}{\Psi^0(y)=\Psi(y)\psi_E(d_1r_c y)
  = Q_\theta^0(Ty) Q_0(T(r_c y))
    \psi_D(-z_D N_{E/D}y)\,\psi_E(d_H(1)r_c y),}
\end{equation}
where \(T=\Tr_{E/D}\) and \(Q_0\) is as in
\eqref{calc:196e}. The substitution for the test minor has
margin \(I-f+\lambda-B/2>0\). In \eqref{calc:148h}
the trace to \(H\) of \(r_c y\) has order at least
\(A/2-B+\lambda/2>-B/2\), allowing \eqref{calc:130b}.
Above \(Y_+\) all factors are one since the last trace has
order \(>(A-3B/2+\lambda)/2>0\).
The first two factors are also one at \(-\delta\)
by the gain \((B-\epsilon)/4>0\) on their arguments
over the respective midpoints.

At \(x_a\) and on \(v y\ge Y_-\) the actual to formal
ratio is
\(\psi_E(-z_E y^3/3)\,\psi_H(-cT_4(y)).\)
For the test trace the margin above \((t-B)/2\)
is at least \(I/2+\lambda-B/4\). At \(x_a\) the
second minor has order at least \(2X+I\) by \eqref{calc:127d}
and \(2\Gamma>I\). On the ideal its order is
\(\ge2Y_-+\Gamma\), with margin \(I-(B+\epsilon)/2>0\).
The fourth norm is ordinary throughout by
\(8X+B-t=2(V+g+\lambda)+B-\epsilon>0\).
The source norm is ordinary by \(4X-m=V+g+\lambda>0\).
For the test products and the source denominators use
\begin{equation*}
\fitmath{.987\linewidth}{4X+2W-A>M,\quad 4X+2W-B>M,\quad
 5X+W>M,\quad 6X+\Gamma+B>M .}
\end{equation*}
For example the first margin is \(V+g+\lambda+2\ell\),
the last is \(2(V+g)+\lambda+B/2\), and
\(5X+A-M=3I/2-f-3\epsilon/2+\lambda>0\)
by \(\epsilon<I-f\). This is the expansion of \eqref{calc:126c}
with the test fourth term retained.

On \(v y\ge Y_-\) the cube vanishes since
\(3Y_-+W-M=(m-B)/2>0\) by \(m\ge2f>I-\epsilon\)
and \(2f\ge I>B\). The fourth term is the additive
phase of \eqref{calc:218b}, trivial above \(Y_+\) since
\(4Y_++B-t=B-\epsilon>0\).
Since \(Y_-+Y_+=M-W\) and
\(v\delta-Y_-=(B-\epsilon)/4>0\), Step~2 of
Proposition~\ref{calcs:D3.2} with centre \(x_a\) and residual
coefficient \(\Xi\) gives the extra factor \(1/\Psi^0(-\delta)\). Inverting \eqref{calc:218d} at \(-\delta\) gives the
trace term with coefficient \(+d_H(1)r_c\). This is the
same sign as for \(-d_H(1)r_c\) in \eqref{calc:218c}, since
the term is trivial off the endpoint and has square one
there. Thus the extra factor is exactly
\begin{equation}\label{calc:218e}
\fitmath{.86\linewidth}{\psi_F((K+\alpha C_2)\mathcal V(n_d)).}
\end{equation}
For the strict source the repeated-line list \eqref{calc:195a} uses
\(B>\epsilon,\ 2u<I\) and precision \(2\epsilon\);
the extra list factor is \(\psi_F(K\mathcal V(n_d))\).
For completeness \eqref{calc:194d} through this precision now uses
\begin{equation*}
\fitmath{.987\linewidth}{d_1\equiv d_{D/R}^{\rm raw}(1)+d_R(1)
              \quad\text{modulo orders }>-f-I/2+\epsilon/2.}
\end{equation*}
Indeed test \(E_2\) on \(v y\ge-I/2-\epsilon/2\)
and keep the norm of the relative trace since its argument
has order \(\ge f-I/2-\epsilon/2>-I/2\).
The other representative is that of \eqref{calc:166e}.
Quartic norms add through relative order \(2\epsilon<I\);
the extra norm is exactly \(\eta^2\) in the polynomial
of \eqref{calc:208b}, and the mixed coefficient has relative gain
\(\ge\min(I-V,2f-V)>2u\).
Thus \(C_2\) agrees with the full quadratic coefficient
change \(h_2\) through that precision. The repeated
scalar-line calculation of Proposition~\ref{calcs:D4.11} still applies since its
individual deficits are \(\le\epsilon<I-f\),
\(5X_0+A-h'=3I/2-f-3\epsilon'/2+2\lambda'>0\),
and \(I+8X_0-h'=3I-2f-3\epsilon'+2\lambda'>0\).
The remaining margins there use \(V+g'>0\),
\(2\epsilon'<I\), and the adjoints just checked.

At the centre \(N_a=T_4(x_a)\) agrees with
\(C_2c^2/P(-c)\) up to order \(\ge4X+2\Gamma\),
sufficient since \(4X+2\Gamma+B-t\ge2(V+g+\lambda)>0\).
The cube gives the prescribed cubic by \eqref{calc:125c} since the
square approximation has gain \(\Gamma\), tracing its
error gives at least \(I\) by \(\Gamma+r=I\) on
products, and \(D_0>I+3f-(I-f)=4f\).
Here \(\Gamma>I/2\) suffices for the initial replacement
in the cube since the required gain is
\(M-W-3X=(f-r-V-(M-D_0)-3\lambda)/2\).
The displacement is test-ordinary by the same fourth
bound and the odd coefficients of \eqref{calc:192b}.
In the constant projection its odd terms start at order
\(2I-\epsilon\) and gain \(B\); the even term only
requires relative precision \(2b<B\).
Thus the quadratic character gives
\(\psi_F(\alpha C_2\mathcal V(n_d))\). This and
the repeated-line factor give \eqref{calc:218e}.

For the compact differential use \eqref{calc:216a} in the strict tower. The first inequality of
\eqref{calc:154b} holds since \(A>B\), including the strict
upper gap when \(t=3B\). The increment
\(V_*=\alpha\gamma/(\gamma^2+p\gamma+n)\) has order
at least \(P'=M-2B\ge M/3\). In its power basis
the constant and quadratic terms have weights
\(\ge P'+B>I\). Indeed omit the scaled test trace
and the odd quartic coefficients, at gains \(B,A\)
respectively; the resulting fraction is odd.
Thus the phase of \eqref{calc:142g} vanishes since \(v(2\eta)\ge-I\),
and \(v(E_*+\eta^2)\ge-2D_0+I\) by \(D_0>5I/2\).
The domain in \eqref{calc:141a} follows by rounding from
\(M/3>D_0/2-3I/4\). For equal increments the same
argument uses \eqref{calc:145a}, since \(M/3>(D_0-A)/2\).
The two test quotients are one by \eqref{calc:170b}.
This finishes the strict comparison via \eqref{calc:170e}.

\proofstep{4}{The supplement for equal increments}\hypertarget{proofstep:5090214}{} Now suppose the conjugate increments are equal. 

Now \(f=I/2,\ K=C_4\) in \eqref{calc:144a}.
The cubic at \(x_a\) is killed. Indeed expand
\(1/z_E\) geometrically and trace the \(D\)-factor
to \(R\), then trace from \(RH\), using \(r_c\in RH\).
The gain is \(A+B/2\), leaving margin
\((B-\epsilon)/2+\lambda>0\) in
\(\psi_E(-D_2^3 r_c^3/z_E^2)\).
The fourth term at \(x_a\) and the constant projection
are as above, with \(h_2=C_2\). For the linear displacement from \(C_4\) we have
\(v(C_4c/P(-c))\ge4M-t-6I\ge2I-\epsilon .\)
The last inequality uses \(M\ge D_0=3I-u,\ u<I/2\)
and \(M=3I-\epsilon-\lambda\):
\(4M-t-6I-(2I-\epsilon)=I-2\epsilon-2\lambda>0\).
Moreover \(v(C_4 c^2/P(-c))\ge-2\epsilon\);
in the \(H\)-trace its leading rational approximation
is ground, and all other terms gain \(B\) or more.
Indeed replace \(c^2\) by \(-n\) and \(P(-c)\)
by \(J_d\) at relative precision \(B\).
The ground term gains \(e>2\epsilon\) on tracing,
and the errors gain \(2B>2\epsilon\).
Thus this additional displacement contributes one
to the test phase.

It remains to check
\begin{equation}\label{calc:218f}
\fitmath{.86\linewidth}{\mathcal R(Q(\beta))
                    =\psi_F(-C_4\mathcal V(n_d)).}
\end{equation}
Here \(B>\epsilon\), so the calculation following
\eqref{calc:212b} applies in both depth orders. In particular
the product \(e_1e_2\) has been retained even when \(e_2\)
is a unit. This gives \eqref{calc:218f} with \(d=c\).
Now \eqref{calc:218e} is the product of \eqref{calc:218f}
with the constant projection as required. The formal
normalizations and power-basis transport are those of
\eqref{calc:144a}, \eqref{calc:170a}, proving the equal-increment comparison as well.
\end{proof}

\begin{lemma}[Odd polynomial coefficients and the compact unit]\label{calcs:D4.44}
In either displaced family, suppose a scalar dominates at
height \(M\), with
\(\epsilon=2A-M\ge0\), \(\epsilon<B<I\),
\(2\epsilon<I\), and \(M>3B\).
The combined phase of \eqref{calc:219a} equals the odd
constant-projection phase
\[
 \psi_F\!\left(\frac{\alpha q(h_1+h_3n_d)}{P(0)+n_d^2}\right)
\]
times the compact discrepancy at
\(V_*=\alpha(\gamma+q)/Q(\gamma)\).
This is an identity of signs and holds also at the reference.
\end{lemma}
\begin{proof}
For both \eqref{calc:216c} and the dominating case of \eqref{calc:218a} take
\(q\ne0,\ M=h>\max(t,D_0),\ \epsilon=2A-M\ge0\),
\(a_0=I-B>0,\ J_d=P_0+n_d^2,\ z_E=\beta+d\).
Write \(f=l/4\) for strict pairs as in \eqref{calc:208b}
and \(f=I/2\) for equal increments. Put
\begin{equation*}
\fitmath{.987\linewidth}{\mathcal H=P_*-P=h_3 X^3+h_2 X^2+h_1 X,\quad
  C_2=N_Dd_1,\quad K=N_D\rho_1,\quad b=\alpha q,\quad
  \rho=\epsilon-2a_0 .}
\end{equation*}
Here \(d_1\) and \(\rho_1\) represent the second minor
and fourth norm as in \eqref{calc:131f}, \eqref{calc:194c}, or \eqref{calc:144b}.
Only \(M>3B,\ \epsilon<B<I,\ 2\epsilon<I\) are needed
for the following calculation in these cases. For \eqref{calc:218a}
use \(B\ge I-\epsilon>\epsilon\), and for \eqref{calc:216c} use
\(B>2\epsilon\). The combined phase
\begin{equation}\label{calc:219a}
\fitmath{.86\linewidth}{\psi_F\left(\frac{K b+C_2^2 b^2/K}{J_d}\right)}
\end{equation}
equals the odd constant projection
\(\psi_F(b(h_1+h_3 n_d)/J_d)\) times the compact
discrepancy on \(V_*=\alpha(\gamma+q)/Q(\gamma)\).
This is an identity of signs, valid also for the reference.

The compact increment has order \(P=M-2B=2f-\rho\).
Indeed \(P>M/3\) and \(D_0<3I\), so \(2P>D_0-I\).
In particular \eqref{calc:142g} holds at this input by \eqref{calc:216a}
at the displayed compact polynomial, since
the relative label needs no preliminary adaptation.
In the equal case use \eqref{calc:145a}, since \(P>M/3>5I/6\).
For both cases the constant and quadratic coefficients
of \(V_*\) may be replaced by
\(g_0=b n_d/J_d,\qquad g_2=b/J_d.\)
Indeed \(1/Q(\gamma)\) agrees with
\((\gamma^2+n_d)/J_d\) to relative order at least
\(B>\epsilon\), and \eqref{calc:142g}, \eqref{calc:145a} need at most
\(I-P\le\rho\). The scalar norm contributes only
its trace since \(M+I>4B\).

\proofstep{1}{Two adjunctions for the second minor}\hypertarget{proofstep:5095320}{} 

Take \(w=N_{E/D}r_d\in R\) from \eqref{calc:127d}, \(z_D=\beta+w\).
Then \(w^2\) agrees with \(n_d\) up to signs to
relative order \(I\), by the two norms following \eqref{calc:213g}.
Consequently \(N_Dz_D\) agrees with \(J_d\) to
relative order \(I\), since the mixed terms gain \(I\)
and \(N_D w=(N_R w)^2\).
Choose \(r_b\in R\) with square and norm agreeing
with \(b\) to precision \(I\) by \eqref{calc:130b}.
The key equality is
\begin{equation}\label{calc:219b}
\fitmath{.86\linewidth}{\begin{aligned}
 \psi_F(C_2^2 b^2/(KJ_d))
  &=\psi_D(d_1^2 r_b/z_D)
    =\psi_F(E_2(d_1r_b/z_D))\\
  &=\psi_F\left(\frac b{J_d}
                 (E_2(d_1\beta)+n_d E_2(d_1))\right).
 \end{aligned}}
\end{equation}
For the first equality put \(u=d_1^2r_b/z_D\). Then
\(v u\ge-A-\rho/2\), so \(v(u/\rho_1)\ge-\rho/2
\ge-\epsilon/2\). Applying \eqref{calc:194c} at one gives
\[
 \psi_D(u)=\psi_F\!\left(
       \frac{C_2^2 (N_R r_b)^2}{K N_D z_D}\right).
\]
The argument has order at least \(-2\rho\), so the norm
substitutions are valid by \(I>2\rho\).
For the second use \eqref{calc:131f}, since the input has order
\(\ge-I/2-\rho/2>-A/2\).
For the last remove \(r_b\) by \eqref{calc:196a}'s square scaling,
and use \(1/z_D\equiv(\beta+w)(\beta^2+n_d)/J_d\)
to relative precision \(I\).
The polar gain \(A=I+f>I+\rho\) separates the four
monomials. The multipliers \(w,\beta^2\) have squares
agreeing up to signs with \(n_d,P_0\) to precision \(I\).
The square scaling for \(w\in R\) costs gain \(2I\)
as in \eqref{calc:196a}. For \(\beta^2\), first replace it by
\(-N_{D/R}\beta\) with relative gain \(f>\rho\),
then use the same scaling in \(R\). Thus the errors
exceed the deficit \(\rho\), giving \eqref{calc:219b}.
For equal increments this works also by \eqref{calc:144d}.
In that family \eqref{calc:145f} kills the \(E_2(d_1)\) term
since \(v(b n_d/J_d)=P>I/2\).
The remaining term gives \eqref{calc:145a}, and \(h_1=-K,\ h_3=0\)
prove \eqref{calc:219a}.

\proofstep{2}{The strict tower}\hypertarget{proofstep:5097123}{} Now suppose the tower is strict. 

Write \(s_R=d_R(1),\ \eta=-N_R s_R,\ \delta=\delta_R,\)
\(Y=N_{D/R}\beta,\ p_R=\Tr_{D/R}\beta\).
We use \(D'\) for the raw relative norm representative
\(\psi_D(D'x)=\psi_R(N_{D/R}x)\qquad(vx>-A/2).\)
Here \(vD'=-I/2-f\) and
\(N_{D/R}D'\equiv-\delta\) to relative order \(f\).
By the decomposition of \(E_2\), we may use
\(d_1=D'+s_R\) on this same domain, since
\(-A/2+f>-I/2\). Write \(T_x=\Tr_{D/R}(D'x)\)
for \(x=1,\beta\). We claim
\begin{equation}\label{calc:219c}
\fitmath{.86\linewidth}{N_R T_x\equiv \eta\Tr_R N_{D/R}x
                     \pmod{v>2vx-I+\rho}.}
\end{equation}
If \(\rho<0\), both the required terms in \eqref{calc:219b} and the
compact and odd projection exponents are already killed
by the valuation bounds, so take \(\rho\ge0\).
On \(v y\ge -v x-I/2-\rho/2\) in \(R\) use
\begin{equation*}
\fitmath{.987\linewidth}{\psi_R(T_xy)=\psi_R(N_{D/R}x\cdot y^2)
       =\psi_F(-(\Tr_R N_{D/R}x) N_R y).}
\end{equation*}
Indeed the term
\((\Tr_R y)\Tr_R(y N_{D/R}x)\)
has order \(\ge I-\rho>0\). The last adjunction
of \eqref{calc:130b} holds on this ideal since
\(v\Tr_R N_{D/R}x\ge 2vx+I\).
Duality gives a difference of order \(>vx-I/2+\rho/2\)
from its representative. Taking the quadratic norm
gives \eqref{calc:219c} by the gain \(I>\rho\).

For \(x=1,\beta\) now compute
\begin{equation}\label{calc:219d}
\fitmath{.86\linewidth}{\begin{aligned}
 E_2(d_1x)\equiv{}&
 -\Tr_R((\delta+\eta)\overline{N_{D/R}x})\\
 &+\eta\Tr_R N_{D/R}x
       -\eta N_R(\Tr_{D/R}x)
                     \pmod{v>2vx-2f+\rho}.
 \end{aligned}}
\end{equation}
In the trace of the relative norm,
\(N_{D/R}d_1\equiv-\delta-\eta\) at the stated
precision after tracing. Indeed the mixed term
\(s_R\Tr_{D/R}D'\) has order
\(\ge-3I/2\), the pure terms have precisions
\(f,I>\rho\), and conjugating \(N_{D/R}x\)
up to sign introduces a second trace gain \(I\).
In the norm of the relative trace use \eqref{calc:219c}
and separate the contribution of \(s_R\) by the
outer polar gain \(I\). This gives \eqref{calc:219d}.
Signs at the resulting precision are immaterial.

The first line of \eqref{calc:219d} gives \(h_1,h_3\) at
\(x=\beta,1\), respectively. Its second line contributes
in \eqref{calc:219b} the exponent
\begin{equation*}
\fitmath{.987\linewidth}{2\eta g_0+\eta(\Tr_R Y
                                          +N_R p_R)g_2 .}
\end{equation*}
Indeed the term \(4\eta g_0\) has positive order.
By \eqref{calc:208b},
\begin{equation*}
\fitmath{.987\linewidth}{E_*+\eta^2=\Tr_R Y+N_R(p_R+\delta+\eta)+\eta^2
     \equiv \Tr_R Y+N_R p_R+N_R\delta
                  \pmod{v>-2D_0+2I-2f+\rho}.}
\end{equation*}
Here \(p_R,\delta,\eta\) have orders at least
\(-D_0+f\), so all mixed terms gain \(I\) above
twice that order, and the two copies of \(\eta^2\)
gain \(e\). This congruence suffices after multiplication
by \(\eta g_2\) since \(M>D_0\).
The discrepancy in \eqref{calc:142g} therefore differs from that
second line precisely by \(\eta N_R\delta\,g_2\).
This equals \(K b/J_d\) in the character, by \eqref{calc:194c}
at one and \(v(K b/J_d)\ge-\epsilon\).
Together with \eqref{calc:219b} this proves \eqref{calc:219a}.
\end{proof}

\begin{proposition}[Dominating scalars in the intermediate test interval]\label{calcs:D4.45}
In either displaced family, assume the interval conditions
of \eqref{calc:218a} and let \(q\ne0\) be a scalar
dominating both original depths. Then the signed comparison
holds, including both scalar norm corrections and the two
scalar endpoints at \(q\).
\end{proposition}
\begin{proof}
Since the scalar dominates, \eqref{calc:218a} gives
\begin{equation*}
\fitmath{.987\linewidth}{\begin{gathered}
 M=h>\max(D_0,t),\quad M>3B,\quad
 \lambda=0,\quad \epsilon=2A-M,\quad \epsilon<B\le2\epsilon<I,\\
 a_0=I-B,\quad P_1=M-2B>B,\quad
 X=(I-\epsilon)/2,\quad m=M-A,\\
 Y_-=m/2-B/4,\qquad Y_+=m/2,\qquad
 x_a=d_1r_d/z_E .
 \end{gathered}}
\end{equation*}
We use the full numerator \(Q(X')=N_H(X'+d)\) and the two
scalar endpoints at \(q\) in \eqref{calc:170a}, as in \eqref{calc:197a}.
Here \(Q(\beta)=N_{E/D}z_E\).
Two scalar effects can survive on the residual ideal.
We include the scalar norm of the fourth minor in its
ordinary coefficient over \(H\), and represent the
scalar norm of the second minor separately.

\proofstep{1}{The two additional linear terms}\hypertarget{proofstep:5101693}{} 

Write \(w_q=d_H(q)\) for \eqref{calc:130b}, \(v w_q=-M/2-B\).
Set \(d'=d+w_q\). Then \(v(d'/d-1)=P_1/2>0\).
Take \(\Xi'\) by the construction of \eqref{calc:218b} at \(d'\)
on the same closed ideal \(v y\ge Y_-\). This construction
uses only \(v d'=-M,\ v\Tr_H d'\ge-M+B\).
In particular, with the same trace-one element \(\zeta\),
the same difference \(U=\bar V_\zeta-V_\zeta\) works.
On this ideal
\begin{equation}\label{calc:220a}
\fitmath{.86\linewidth}{\begin{aligned}
 (\xi\chi_H)(1+T_4(y))&=\psi_H(d'T_4(y))=\psi_E(\Xi' y),\\
 \psi_F(q N_H T_2(y))&=\psi_E(L_2 y),\qquad
             L_2=d_1r_{w_q},\quad r_{w_q}\in RH .
 \end{aligned}}
\end{equation}
Indeed \(4Y_-=M-B-\epsilon>(M-B)/2\), by \(M>3B\)
and \(B>\epsilon\). Thus the ordinary coefficient of the
scalar pullback at this argument is \(q+w_q\) by \eqref{calc:130b}.
For the second equality in the next line,
\(vT_2(y)\ge m+I-B>(M-B)/2\), with margin
\(I-(B+\epsilon)/2\). Hence apply \eqref{calc:130b} and replace
\(w_qT_2(y)\) by \(T_2(r_{w_q}y)\) using \eqref{calc:127d},
with margin \(2I-3B/2-\epsilon/2>0\).
In \eqref{calc:148h} the two norm margins are
\((M-3B)/2,\ M/2+A-3B>0\).
The trace to \(D\) reaches \eqref{calc:131f} since
\(v(r_{w_q}y)+\ell+A/2\ge M/4-B/2>0\).
This proves \eqref{calc:220a}.

With \(G=d_H(q)-d_H(1)r_d\), \eqref{calc:218d} becomes
\begin{equation}\label{calc:220b}
\fitmath{.86\linewidth}{\Psi^0(y)=Q_\theta^0(Ty)\,Q_0(T(r_dy))\,
       \psi_D(-z_D N_{E/D}y)\,\psi_E(-G y),
      \qquad T=\Tr_{E/D}.}
\end{equation}
Indeed the trace argument at \(q\) has order
\(\ge Y_-+W-B=M/2+A/2-B>(M-B)/2\).
The two trace norms therefore have the representatives
in \(G\), as in \eqref{calc:199d}. The minor substitution has margin
\(I-f-B/2>0\) by \(B/2\le\epsilon<I-f\).
The formal expression is trivial above \(Y_+\), using
\(2A>3B\).

\proofstep{2}{Localization with the full fourth character}\hypertarget{proofstep:5103591}{} 

At \(x_a\) and on \(v y\ge Y_-\) use the integrand ratio
\eqref{calc:192g}. The estimates in \eqref{calc:218d} for the test and the
source persist. In particular the fourth factor is kept
intact at \(x_a\). The scalar at the ground trace is ordinary,
and its second increment is ordinary by the gain \(I\)
above twice the argument order in the tower through \(D\).
For the product bounds in \eqref{calc:192g} we have
\begin{equation*}
\fitmath{.987\linewidth}{\begin{gathered}
 5X+W>M,\quad 6X+I-M=2(V+g)>0,\quad
 4X+2W-A>M,\quad 4X+2W-B>M,\\
 8X-M\ge-\epsilon,\qquad 4X>2\epsilon .
 \end{gathered}}
\end{equation*}
The removed degree-eight term is part of the full scalar
norm of \(1+T_4\). On the ideal the second-minor norm has
order \(\ge 2(m+I-B)=M-\rho>M/2\), and at \(x_a\)
it is killed by \(2X+I>M/2\).
The product of this norm with the removed increment is
therefore killed as well, since \(4X>2\epsilon,\ \rho\le\epsilon\).
This gives \eqref{calc:192g} on both sets without assuming \(8Y_->M\).

The residual cube is killed since \(3Y_-+W-M=(m-B)/2>0\).
Set
\(L=\Xi'+L_2,\qquad \delta'=L/z_E .\)
We have \(v\Xi'=-A-M/4,\ vL_2\ge v\Xi'+a_0/2\).
Consequently \(v\delta'=m/2-\epsilon/4>Y_-\),
so both extra linear terms are trivial above \(Y_+\).
Here \(Y_-+Y_+=M-W\). By Step~2 of
Proposition~\ref{calcs:D3.2} with centre \(x_a\) and
residual coefficient \(L\), the quotient after the centre
values is \(1/\Psi^0(-\delta')\). Both trace
arguments in \eqref{calc:220b} exceed their midpoints by at least
\((B-\epsilon)/4\), and \(G\delta'\) has margin
\((M-3B)/4>0\). Thus this quotient is precisely
\begin{equation}\label{calc:220c}
\fitmath{.86\linewidth}{\psi_D(z_D N_{E/D}\delta').}
\end{equation}
\proofstep{3}{The centre norm and the two odd terms}\hypertarget{proofstep:5105289}{} 

Compute the norm first to \(D\) and then to \(F\).
The mixed trace of \(\Xi'\) and \(L_2\) gains at least
\(\ell+a_0/2=I/2-B/4>\epsilon/2\) over \(2v\Xi'\).
The outer norm raises this gain to \(>2\epsilon\) by
\(I>2\epsilon\), and the mixed quartic terms are killed
at the same precision. Hence, relative to \(8v\Xi'\),
\begin{equation}\label{calc:220d}
\fitmath{.86\linewidth}{N_{E/F} L\equiv
              K^2 N_H(d') U^2+C_2^2\alpha^2q^2
                  \quad\text{to order }>2\epsilon.}
\end{equation}
For the last term use \eqref{calc:127d} at \(w_q\) to precision
\(2\Gamma=2I-B>I\), and square the norm approximation
\(N_Hw_q\equiv-\alpha q\) of precision \(B\).
This gives precision \(\ge\min(2B,I)>2\epsilon\).
Also, relative to order \(-2M\),
\begin{equation*}
\fitmath{.987\linewidth}{N_H(d')\equiv n_d-\alpha q
                       \quad\text{to order }>2\epsilon,}
\end{equation*}
since the mixed trace gains \(P_1/2+B=M/2\) and
the norm error gains \(P_1+B\). In multiplying
\(-\alpha q\) by \(U^2\) one may use one, since
\(P_1+2a_0>B+2a_0>I>2\epsilon\) by \eqref{calc:218b}.

We use \eqref{calc:194c} at one on \eqref{calc:220c}, whose argument has order
\(-A-\epsilon/2\). The denominators are those of \eqref{calc:218c}.
For \(n_d U^2\) use \eqref{calc:218c}, where the trace term
is trivial by \(M>3B\). We obtain
\begin{equation}\label{calc:220e}
\fitmath{.86\linewidth}{{\psi_F\left((K+\alpha C_2)\frac{n_d}{J_d}\right)
 \psi_F\left(\frac{K\alpha q+C_2^2\alpha^2q^2/K}{J_d}\right).
 }}
\end{equation}
All exponents have order at least \(-2\epsilon>-e\).
The first factor gives \eqref{calc:214c} and the even projection.
The second is exactly \eqref{calc:219a}, including its trace-norm
correction to the odd projection.

For completeness, at \(x_a\) the two fourth increments
\(T_4(x_a)\) and \(\mathcal X_d\) agree to order
\(\ge 2I-\epsilon>M/2\) by \eqref{calc:214a} and \eqref{calc:127d}.
The comparison of their full character values therefore
uses just the additive difference, since
\(4X+2I-\epsilon-M=2(V+g)>0\).
In it the change from \(T_4(x_a)\) to \(C_2 d^2/P(-d)\)
has margin \(4X+2\Gamma+B-M=2(V+g)+\epsilon>0\).
The cube has the scalar-list value by \eqref{calc:125c}, as in Proposition~\ref{calc:218}
with \(d\) instead of \(c\). The needed initial gain is
\((f-B/2-V-g)/2<\Gamma\), and the projected gain is
\(\Gamma+B/2=I\). Thus \eqref{calc:214a} gives the additive transfers.
The even and odd displacements have orders at least
\(2I-2\epsilon,\ 2I-\epsilon\), respectively,
both \(>B\). For their projections the necessary precisions
are \(2(\epsilon-a_0)<B\) and \(\rho<B\).
The scaled inverse component gains \(B\), giving the
constant projection of \eqref{calc:197f} with the coefficients
of \eqref{calc:219a}. The test steps use \(A>B,\ M>3B\), and
the scalar norm of the compact differential has only its
trace by \(M+I>4B\), as in \eqref{calc:219a}. The formulas include
the common test coefficient when \(t>4B\), since then
\(M-2B>I\). Retaining the two scalar endpoints
in the divisor as at the end of \eqref{calc:196a}, \eqref{calc:170e} proves the
signed equality. This finishes \eqref{calc:218a} with all translates.

\proofstep{4}{Norm and translation at \(f=I/2,\ V=0\)}\hypertarget{proofstep:5108539}{} We verify the norm and translation calculations from Proposition~\ref{calc:218} through \eqref{calc:220a}.  The same argument works at the critical values \(f=I/2,\ V=0\) used in Proposition~\ref{calcs:D5.21}, with the alternative domain check there for the fourth adjoint. When \(q\ne0\), the centre margin just above has the extra term \(\epsilon\), since \(2\Gamma=2I-B\). The separate denominator margin \(4X+2I-\epsilon-M=2(V+g)\) is exact. The inequality \(8X>t\) used in the proof of \eqref{calc:192g} is unavailable here. At the centre divide out the entire test factor at \(1+T_4\) and the scalar factor at its entire norm. The products with the first and second test minors are killed by \(5X+W>M,\ 6X+\Gamma+B>M\). For the ground products the term at \(8X\) has deficit at most \(\epsilon\), whereas the ground trace and second minor have orders at least \(X+W,2X+I>\epsilon\), respectively. On the ideal retain the second-minor norm at order \(\ge M-\rho\), ordinary since \(\rho\le\epsilon<M/2\). Its product with the removed term is killed by \(4X>2\epsilon\). At the centre the second-minor norm itself dies by \(2X+I>M/2\). Thus this step needs no linearization of \(1+T_4(x_a)\) before the comparison with the displacement unit. Only on the closed ideal do we use \(4Y_-=M-B-\epsilon>(M-B)/2\).

For the two translations, the actual multiplier from \(x_a\) to \(x_a+(1+x_a)y\) is its original unit summand at \(y\) times \(\psi_E(z_E x_a y)\). The formal translation from \(x_a\) to \(x_a+y\) has exactly the same cross term. The first change of variables preserves measure since \(v x_a>0\). The extra linear character is trivial above \(Y_+\) and \(Y_-+Y_+=M-W\), so both localizations have the same centre and dual ideals. On the remaining ideal \(\delta'\) exceeds \(Y_-\) by \((B-\epsilon)/4\). Completing the square gives the reciprocal centred value at \(-\delta'\), with no sign from a change of measures. In \eqref{calc:220d} the error from the mixed trace has relative order at least \(r_0=I/2-B/4>\epsilon/2\). The outer norm raises it to at least \(\min(A+r_0,I+2r_0,A+3r_0,4r_0)>2\epsilon\) by \eqref{calc:139c}. The same bounds add the two pure norms to this precision. Finally replacing \(U^2\) by one is permissible only on the term at \(-\alpha q\) by \(P_1+2a_0>I\). The other term needs the full \eqref{calc:218c}. These checks of \eqref{calc:220c}--\eqref{calc:220e} retain the trace-norm correction and use the original source refinement and \eqref{calc:148h}.
\end{proof}

\chapter{The critical increment and odd descent}\label{ch:critical}

The remaining case of the odd construction has a single projective
break. We construct the inverse after fixing a plane of leading
differences and then prove that the result is independent of that
plane. The comparison at low odd conductor and descent along an
odd tame tower complete the proof of Theorem~\ref{thm:modd}.

\section{Signed comparison at the critical increment}\label{app:D5}\runningguide{Part \thepart\quad\S\thesection\qquad Signed comparison at the critical increment}

At the projective break $s/5$ we take the plane of leading differences as the mark. In the trace-one basis the terms involving $2$ must be retained up to the application of the ground additive character.

\subsection{The upper range and the closest pairs}

\begin{corollary}[The signed correspondence above \(10e\)]\label{calcs:D5.1}
Let \(F\) be a finite extension of \(\mathbf Q_2\), and put
\(e=v_F(2)\). Let \(s>10e\) be odd. Suppose that \(Y\) and \(\Pi\)
correspond under the bijection of Proposition~\ref{calcs:D2.28}
at minimum Swan conductor \(s\). Then \(\det Y=\omega_\Pi\).
For every irreducible representation \(T\) of \(W_F\) of dimension
one or two with local correspondent \(\tau\), the \(L\)- and
\(\varepsilon\)-factors of \(Y\otimes T\) agree with those of
\(\Pi\times\tau\). The same assertions hold for every scalar twist
of the pair \((Y,\Pi)\).
\end{corollary}
\begin{proof}
By Proposition~\ref{calcs:D2.28} it remains to compare the factors
for ramified quadratic cores of odd Swan conductor, including the
primitive ones, and their scalar twists. We use the normalizations
of \eqref{calc:149a} and \eqref{calc:170a}, the scalar moves in
the proof of Proposition~\ref{calcs:D3.50} and the reduction to
ramified towers in Proposition~\ref{calcs:D4.1}.
Every depth and break below is in the final common scale,
with \(D_0=s/4,\ B=j/2,\ t=b/2\ge3B\) for the least
test break \(j\). Set \(M=\max(D_0,t,h)\).
The scalar coefficient is either zero or of height
\(h>\max(D_0,t)\). We may assume \(s<12e\) by Corollary~\ref{calcs:D4.27}.

In a strict pair put \(I=i/2,\ f=l/4\), with \(l\) the
least arithmetic relative inducing break. We have
\(D_0\ge I+3f,\ f>I/2\). For the second inequality
use \eqref{calc:134b}, \eqref{calc:140b} if \(s-2i>3l\), and \(s>5i\) at
equality. As in Corollary~\ref{calcs:D4.27}, \(f=I\) would force \(s\ge16e\).
Above \(B=f+I/2\) use \eqref{calc:208b}, and at equality use
\eqref{calc:210a}--\eqref{calc:210b} and the extension following them.
Below it, \(I<f\) is covered by Proposition~\ref{calcs:D4.28}.
For \(f<I\) use Proposition~\ref{calcs:D4.31} if \(D_0>3I\), and Proposition~\ref{calcs:D4.32}
if \(D_0<3I,\ B>I\). Equality \(D_0=3I\) is excluded
by parity. The remaining strict case has the two
relative trace changes of \eqref{calc:208b}, with \(D_0<3I,\ B\le I\).

For equal increments use Corollary~\ref{calcs:D4.8} at \(s>2w\).
Otherwise \(s<2w\), and put \(I=w/6,\ f=I/2\).
Then \eqref{calc:212a} applies at \(M\ge3I\). Thus the remaining
equal case has \(M<3I,\ B<I\).

Both remaining cases have \(A=I+f,\ u=2A-D_0\) as in
\eqref{calc:214a}. Let \(d=c+q,\ g=|D_0+v d|,\ \epsilon=u-g\).
The gap is positive by the depth parities. The comparisons now follow in four ranges.
If \(B>2\epsilon\), use \eqref{calc:213a} for equal increments.
For a strict pair with \(B<I\), apply \eqref{calc:216c}
when the scalar dominates and \eqref{calc:217a} when \(q=0\).
For \(B=I\) apply Proposition~\ref{calcs:D4.42} in both cases.
If $B\le2\epsilon$ and $B<I-\epsilon$, use \eqref{calc:215a}
in either family.
If $I-\epsilon\le B\le2\epsilon$ and $q=0$, use
Proposition~\ref{calc:218} in either family.
If $I-\epsilon\le B\le2\epsilon$ and $q\ne0$, use
\eqref{calc:219a} and \eqref{calc:220a} in either family.
The range $B>2\epsilon$ includes all external gaps and,
in the strict family, the entire case $B=I$, since $2u<I$.
In the other three ranges one has $0<g<u$.
The two references preceding \eqref{calc:170a} agree by
Proposition~\ref{calcs:D2.28} and the rank-two correspondence.
Thus Proposition~\ref{calcs:D4.1} descends the normalized identities
with their signs, including the step with an already induced
test. The final conductor argument of
Corollary~\ref{calcs:D4.27} uses only oddness of \(s\) and the
compact integral of Lemma~\ref{calcs:D1.1}. Applied over \(F\)
after moving each source twist to the test, it gives the
full factors here as well.

\end{proof}

\begin{proposition}[Lowering a large inducing break]\label{calcs:D5.2}
Let \(Y\) be an irreducible four-dimensional representation of
\(W_F\) of odd minimum Swan conductor \(s>8e\). If \(Y\) is
induced from a quadratic extension of \(F\), the least break
\(i\) of such an extension satisfies \(5i\le s\). If \(Y\) is
induced from a character of a quartic extension but admits no
quadratic inducing field, one can choose a quartic inducing
field with equal increments \(a\) satisfying \(5a\le s\).
In particular, if \(5\nmid s\), every imprimitive \(Y\) admits
a presentation for which the corresponding inequality is strict.
\end{proposition}
\begin{proof}
The strict inequalities in \eqref{calc:140a} are \(s>5i\) and \(s>5a\).

Restriction to wild inertia is irreducible by the odd Swan
argument of the proof of Proposition~\ref{calcs:D3.50}. Thus irreducibility persists under tame
extension. Quadratic self-twists give quadratic inducing
fields by the two eigenspaces of an intertwiner, and conversely.
We use the restriction isomorphism and the rank-two bound
preceding Proposition~\ref{calcs:D2.16}. In a totally ramified
biquadratic tower with both breaks equal, the isomorphism
applies twice strictly below the common break.

\proofstep{1}{A quadratic induction at break \(i>s/5\)}\hypertarget{proofstep:5117133}{} Suppose that \(i>s/5\). 

Write \(Y=\Ind_{P/F}V\), \(S=s-2i\).
The field \(P/F\) is ramified and \(i\le2e\), so
\(2i<S<3i\). If \(V\) is imprimitive, its least
quadratic inducing break is \(\le S/3<i\). The corresponding
quadratic character descends to \(F\), giving a smaller
quadratic self-twist of \(Y\).

Suppose that \(V\) is primitive. We prove that \(Y\)
has a quadratic self-twist of exact break
\begin{equation}\label{calc:222b}
\fitmath{.86\linewidth}{r=s-4i,\qquad 0<r<i.}
\end{equation}
Take a finite Galois tame \(K/F\) such that \(PK\)
contains the maximal tame subfield of the projective
extension of \(V\) over \(P\). We first use the tame cubic
of Proposition~\ref{calcs:D1.52} descended as in \eqref{calc:189f}, then enlarge by an
unramified extension and take the tame normal closure.
The faithful tame action on the projective four-group
has inertia of order one or three.
Write \(t=e(K/F)\), \(P'=PK,\ i'=ti,\ d=tS/3<i'\).
The projective extension over \(P'\) is biquadratic of
sole break \(d\) by \eqref{calc:129a}, with its wild group unchanged.
Thus \(V'=V|_{W_{P'}}\) has exactly three nontrivial
self-twists, all quadratic of break \(d\). The conjugation
action on its full matrix algebra is the regular sum
of the four characters by the commutator pairing.

Choose one of the three quadratic inducing fields \(D/P'\).
It descends to a quadratic \(R/K\) of break \(d\), so
\(D=P'R\). Write \(V'=\Ind_{D/P'}\theta\),
with \(\Sw_D\theta=2d\).
The involution \(\tau\) of \(D/R\) induces the nontrivial
involution of \(P'/K\) and has lower break \(2i'-d\)
by the biquadratic filtration. Hence
\begin{equation*}
\fitmath{.987\linewidth}{\Sw_D(\theta^\tau/\theta)
               =2d-(2i'-d)=3d-2i'=t r .}
\end{equation*}
This is the odd equality in \eqref{calc:129b}, since \(3d-2i'\)
is positive and odd. The ratio is invariant under
\(\tau\), since every multiplicative argument changes
by a unit of order at least \(2i'-d>t r\).
It is inverted by \(\tau\) as well, hence quadratic.
By restriction below \(d\) it is the pullback of a
quadratic character \(\lambda'\) of \(P'\) of break \(t r\).
Thus for the nontrivial conjugation \(\sigma\) of \(P/F\),
lifted to fix \(K\), we have
\((V^\sigma)|_{W_{P'}}\simeq V'\lambda'.\)
To descend, consider \(\Hom(V,V^\sigma)\)
with its natural \(W_P\)-action. On \(W_{P'}\) exactly
one character line has break less than \(d\).
Indeed the four lines are \(\lambda'\) times the four
self-twists of \(V'\). This single line is \(W_P\)-stable
by normality, and carries a character \(\lambda\) of
break \(r\). Thus \(V^\sigma\simeq V\lambda\).
Since \(r<i\), conjugation by \(\sigma\) fixes \(\lambda\)
on \(P^\times\), including a uniformizer. Consequently
\(\lambda^2\) fixes \(V\). It is trivial because \(V\)
is primitive and a nontrivial self-twist of a rank-two
irreducible is quadratic and gives induction.
Restriction below \(i\) now descends \(\lambda\) to
a quadratic character of \(F\). Twisting and inducing
gives \eqref{calc:222b}, proving the first assertion.

\proofstep{2}{A quartic character induction at \(5a>s\)}\hypertarget{proofstep:5120250}{} 

Suppose \(Y=\Ind_{D/F}\theta\) has no
quadratic inducing field. Then \(D/F\) is totally
ramified and has no intermediate quadratic. Its increments
are equal to \(a<2e\). Suppose \(5a>s\). We prove
that there is a second inducing field of equal increments
\begin{equation}\label{calc:222c}
\fitmath{.86\linewidth}{a'=s-4a,\qquad 0<a'<s/5.}
\end{equation}
Let \(K/F\) be the maximal tame subfield of the normal
closure of \(D\), with \(t=e(K/F)\). Then \(K/F\)
is Galois and \(L=DK\) is the normal closure.
The extension \(L/K\) is totally ramified biquadratic
with sole break \(j=ta\), odd since \(j<2te\).
Write \(s'=ts\). The restriction to \(K\) is the
induction of \(\theta'=\theta\circ N_{L/D}\), of Swan
\(s'-3j\) on \(L\). The single double coset follows
from transitivity of the wild four-group. For every
nonidentity \(\sigma\in\Gal(L/K)\),
\begin{equation*}
\fitmath{.987\linewidth}{\Sw_L((\theta')^\sigma/\theta')
                     =s'-4j=:r',\qquad 0<r'<j}
\end{equation*}
by \eqref{calc:129b}, since \(r'\) is odd. As above, the quotient
is quadratic, being simultaneously invariant and inverted
under \(\sigma\). It descends uniquely to a quadratic
character of \(K\) of break \(r'\) by the two restriction
bijections below \(j\). The three quotients are distinct
by irreducibility, so we obtain three quadratic self-twists
of \(Y|_{W_K}\) at \(r'\). None can occur below \(r'\).
Indeed a self-twist must restrict to one of these three
quotients or the identity on \(W_L\), and the nontrivial
characters of \(\Gal(L/K)\) have break \(j\).

Now \(s'>5r'\). At a quadratic inducing field of least
break \(r'\), the strict case of \eqref{calc:140a}--\eqref{calc:140d} would
give uniqueness at this break by the scalar argument of \eqref{calc:140d}. Hence the other case
of \eqref{calc:140a} applies, giving a quartic induction with all
increments \(r'\). These uses of \eqref{calc:140a} require only
\(s'>5r'\) and the least-break choice. By \eqref{calc:140e}
the subgroup \(W_K^{s'/5}\) distinguishes its four lines,
since \(r'<s'/5<(s'-r')/4\). These lines are intrinsic,
so \(W_F\) permutes them by normality. Already \(W_K\)
is transitive. The stabilizer of a line in \(W_F\)
therefore defines a quartic inducing field \(D'/F\)
whose compositum with \(K\) is the new field over \(K\).
It is totally ramified by wild irreducibility. The
increments divide by \(t\) under this tame descent,
giving \eqref{calc:222c}. This proves the two bounds.

The descent here uses character lines only. No signed
factor is descended through an even-degree extension.
For \(5\nmid s\), equality \(5a=s\) is impossible
also for a fractional increment since \(3a\) is integral.
\end{proof}

\begin{proposition}[Strict closest pairs below the absolute bound]\label{calcs:D5.3}
Let \(8e<s<10e\) be odd and suppose \(5i<s\). There is a
bijection between the compact classes with an adapted presentation
of increments \(i,i,b'\), where \(b'>i\), and the representations
induced from rank-two blocks over ramified quadratic extensions
of break \(i\), where the blocks have Swan conductor \(s-2i\)
and relative compact break greater than \(i\). The bijection identifies determinants with
central characters and preserves the signed local factors for all
tests of ranks one and two, including all scalar twists.
These two sets of classes are intrinsic. On the compact side
one must use an adapted presentation to test membership.
\end{proposition}
\begin{proof}
We use the adapted compact presentations of \eqref{calc:140a}. On the arithmetic side write \(R/F\) for the inducing quadratic and \(S=s-2i\) for the Swan of its rank-two block.

\proofstep{1}{Intrinsic partition and inverse}\hypertarget{proofstep:5124537}{} 

Put \(n=(s+1)/2>4e\). In every totally ramified quartic the least increment
\(u\) satisfies \(u\le2e\) by the field argument of \eqref{calc:140a}.
Both adaptations there still exist, even before deciding whether
\(5u<s\). Indeed for \(a_1=\min(2e,\lfloor w/2\rfloor)\)
we have \(2(n-a_1)\ge n\). If the different is not fixed at
the first change, it was and remains at least \(n>4e\), which
preserves \(a_1\). If \(a_2=\min(3e,\lfloor w/2\rfloor)>a_1\)
after this change, then \(a_1=2e\), and
\begin{equation*}
\fitmath{.987\linewidth}{2(n-a_2)\ge n-a_1,\qquad n+a_1>6e,\qquad
                         2(n-a_2)>s-w .}
\end{equation*}
These give exactly the trace error, additive and differential
bounds of the second change. The resulting ordinary grade
suffices at \(n-a(u)\), \(a(u)=\lfloor3u/2\rfloor\).

For two such presentations of one class order their least
increments as \(u\le u'\). If either satisfies the intrinsic
bound, then \(s>5u\), hence \(n+a(u)>4u\). Both labels
are ordinary at \(n-a(u)\). The two comparisons of \eqref{calc:140h}
therefore give weight at least \(n+a(u)+4>4+4u\), without
using \(s>5u'\). Krasner in the equidistant case and the
two distant factors in the strict case give the same alternative
and \(u'=u\). In the strict case they identify \(R\) and
give \eqref{calc:140g}. Thus even the partition by \(5u<s\) is independent
of the adapted choice.

On the arithmetic side \eqref{calc:140a}--\eqref{calc:140d} assume exactly \(s>5i\).
The inequality on the relative compact break is intrinsic,
and \(R\) is the unique inducing quadratic of break at most
\(i\). The block is recovered up to conjugacy. Conversely
induction here is irreducible by the slope \(s/4\) and
integrality of the Swan of each constituent. This sector is
also disjoint from induction of the equidistant kind of \eqref{calc:140e}
with \(5u<s\). Indeed one can use \(W_F^{s/5}\) in \eqref{calc:140e},
since \(u<s/5<(s-u)/4\). The self-twist of break
\(i<s/5\) then fixes the four distinguished lines individually,
forcing \(R\) into the equidistant inducing field. Both quadratic
breaks would equal \(u=i\), and the determinant calculation after \eqref{calc:140b} would give relative compact break \(i\).

For \(s>6i\) use the block part of \eqref{calc:137b}. Enhancement and adaptation give the same classes
by the end of \eqref{calc:143a}, using \(n+i>4i\). For \(5i<s<6i\)
use \eqref{calc:141a}--\eqref{calc:143a}. In \eqref{calc:143a} the initial and final excesses
are \(s-2i>3i\) and \(n+\lfloor3i/2\rfloor>4i\). The
intermediate stability proof uses \(4e\ge2i\), and \eqref{calc:143g}--\eqref{calc:143h}
use \(n\le3i\) and \(n-2i>i/2\). Thus the fixed-label
comparisons descend to inverse maps on classes in both ranges,
with all signs, the unramified quadratic tests and lower scalar
equivariance. Two minimum members of one orbit differ by a
lower twist since the quartic slope is nonintegral. This gives
the claimed inverse on scalar orbits.

\proofstep{2}{Tame descent and the induced bounds}\hypertarget{proofstep:5127551}{} 

The strict inequalities on \(s,e,i\) are homogeneous
under tame scaling. The relative compact presentation persists
by \eqref{calc:182a}, still with relative break larger than the first.
In the shifted range the first dual representative is unchanged
by \eqref{calc:189c} since \(i\le2e\), and \eqref{calc:189d} uses only
\(m'=n'-i'>i'\). The signed scalar comparisons just proved
give \eqref{calc:189e}. The two reference quotients therefore cube and
descend as in Proposition~\ref{calcs:D3.50}, with the same two-power argument.
This reduces primitive tests and primitive relative blocks
without any global assertion about other quartic classes.

In the final scale let \(I=i/2,\ C=l/4,\ B=j/2\) for the
first, least arithmetic relative and least test breaks.
We use \eqref{calc:149a}, \eqref{calc:170a} for the scalar moves and references, with
\(t=b/2\) for test Swan \(b\) and \(M=\max(D_0,t,h)\)
as in the proof of Corollary~\ref{calcs:D5.1}. We have
\begin{equation*}
\fitmath{.987\linewidth}{D_0=s/4>2e\ge2B,\quad D_0>5I/2,\quad
 I/2<C<e,\quad D_0\ge I+3C,\quad t\ge3B .}
\end{equation*}
Indeed \(l>i\) follows from \eqref{calc:134b}, \eqref{calc:140b} in the strict
least-break inequality and from \(s>5i\) at equality.
The upper bound follows from \(D_0<5e/2\). Thus \(l\) is odd,
\(C\ne I\), and \(A=I+C\ne B\). Put \(F_*=C+I/2\).

If \(D_0>4C+I\), use Proposition~\ref{calcs:D4.16}. The common relative coefficient
is available since \(S>4l\). Here
\(D_0>3I,3F_*\), and \(D_0-2A>2C-I=(l-i)/2\ge1/2\).
Consequently \(K=\max(l,\lceil w/2\rceil)<D_0\) for
\(w=2i+l\), as required by Proposition~\ref{calc:131a}, Proposition~\ref{calcs:D3.6}, \eqref{calc:182f}.
The two compact constructions at the true coefficient agree by
their centres and signed scalar factors. The remaining estimates
of Proposition~\ref{calcs:D4.16} use these bounds, \(M\ge3B\) and, in the upper order,
\(D_0>2B\). Equality \(D_0=4C+I\) is impossible by parity.

Suppose now \(D_0<4C+I\). The following checks remove the
hypothesis \(s>10e\) from the argument for strict pairs in the
proof of Corollary~\ref{calcs:D5.1}.

\noindent\(\bullet\)\enspace For \(B<F_*\) and \(I<C\), Propositions~\ref{calcs:D4.18} and~\ref{calcs:D4.28} use
  \(D_0\ge I+3C>3I\), \(A>B\), and \(e\ge\max(B,C)\).
  For \(C<I,\ D_0>3I\), use Proposition~\ref{calcs:D4.31}. Its displayed
  \(A>e\) is needed only for \(A>B\), automatic here.
  In the inherited argument Proposition~\ref{calc:200} for \(B\le I\), use
  \(4B-D_0<I\) and \(A>B\) directly in \eqref{calc:154a}, \eqref{calc:170b}.
  The auxiliary cutoff \eqref{calc:207a} requires only
  \(D_0>3\max(I,C)\).

\noindent\(\bullet\)\enspace At \(B=F_*\) use \eqref{calc:210a}, including its final extension.
  The bounds are \(B>I,\ A>B,\ M\ge3B>2A\),
  with \(M+e\ge4B\) and strict inequality for \(M>3B\).
  The endpoint \(M=3B\) uses \eqref{calc:210b}.

\noindent\(\bullet\)\enspace Above \(F_*\), \eqref{calc:208a} still applies for \(D_0>3I\).
  The smaller-depth bound in the upper order is
  \(D_0>2B\), available here. For \(C<I\) drop the
  assertion \(A>e\) in its scalar transport. The external
  list and \eqref{calc:125c} use \(3C+V>2I\), \(D_0>4C\) and
  \(M+B>4F_*\), where \(V=D_0-I-3C\). The quadratic
  displacement is killed by \(M\ge3B>3F_*>4C\).
  For \(C<I\) in this order if \(A<B\), then \(P=M-2B\ge B>A>2C\).
  Both phases of \eqref{calc:202b} are one by \(M>2B+2C,4C\).
  The average for \(M>3B\) therefore uses the
  \(P>2C\) case of Proposition~\ref{calcs:D4.22} with ordinary precision
  \(\max(0,4B-M-A,(4B-M-I)/2)<B-F_*\).
  At \(M=3B\) use the positive \(d_0=B-A\) row of
  \eqref{calc:208a}, with its strict gain \(B-F_*-d_0=I/2\).
  The compact differential and inverse-coefficient transport
  there use the two-sided bounds of Proposition~\ref{calcs:D4.22}, including the
  \(d_0\ge0\) test calculation.

\noindent\(\bullet\)\enspace Finally \(D_0<3I\) implies \(I>2e/3\), hence
  \(A>3I/2>e\ge B\), and \(I/2<C<2I/3\).
  This replaces \(A>5e/4\) in \eqref{calc:208b}, supplying exactly
  \(A>B\) and \(d_0<0\) there. We use the two relative trace
  changes of \eqref{calc:208b}, then \eqref{calc:208b} above \(F_*\) and Proposition~\ref{calcs:D4.32}
  between \(I\) and \(F_*\). For \(B\le I\) apply the argument for strict
  pairs in the proof of Corollary~\ref{calcs:D5.1}, using \eqref{calc:214a}--\eqref{calc:220a}. Its source bounds are
  \(V\ge0,\ 0<u=2A-D_0=I-C-V<I/2<C\) and
  \(2u<I\le e\). In particular \(B=I\) uses
  Proposition~\ref{calcs:D4.42} with \(M\ge3I>D_0\).
  For \(M>3I\) and \(\epsilon\ge0\) its bounds
  \(3\epsilon<I,\ 2\epsilon<C\) follow from
  \(\epsilon<2C-I\) and \(3C<2I\).
  At \(M=t=3I\) we have \(q=0,\ \epsilon=2C-I\).
  For \(0\le r\le I/2\) the residual margin
  \(I-r-\epsilon\) is positive, and if
  \(d_*=2(C+r-I)\ge0\) then
  \(d_*\le\epsilon<I/3<I-C\le r\).
  Thus the closed test of \eqref{calc:217b} remains available
  there, while \(d_*<0\) uses only the trace contribution.
  These bounds use \(I/2<C<2I/3,\ I\le e\).

Oddness excludes \(D_0=3I,3B\), so the cases above exhaust the stated sector. Signed descent completes the comparison and inverse.
\end{proof}

\begin{proposition}[Equal increments below the absolute bound]\label{calcs:D5.4}\label{calc:223}
Let \(8e<s<10e\) be odd. There is a bijection between
quartic character inductions with equal increments \(a=w/3<s/5\)
and compact classes admitting an equidistant presentation
as in \eqref{calc:140f}--\eqref{calc:140h} with the same property.
It identifies determinants with central characters and preserves
the signed local factors for tests of ranks one and two, including
all scalar twists. Together with Proposition~\ref{calcs:D5.3},
this accounts for precisely the classes in \eqref{calc:223a}.
\end{proposition}
\begin{proof}
\proofstep{1}{Recovering fields and characters in both sectors}\hypertarget{proofstep:5133239}{} 

The arithmetic calculation \eqref{calc:140e} uses \(s-w>2a\).
For two candidate fields of increments \(a,a'\), replace
the common subgroup after \eqref{calc:140e} by
\(W_F^{(s-\max(a,a'))/4}.\)
Its index in the upper numbering is strictly greater
than both breaks and at most both pairwise distinguishing
breaks. Thus it recovers the same four lines in any two
presentations. With one field use \(a'=a\).
This gives irreducibility and intrinsic recovery of the
field and character. To compare with a quadratic inducing
field of break \(i\) satisfying \(s>5i\), use
\(\max(a,i)\) instead. Its self-twist fixes the four lines,
so the quadratic field lies in the quartic and the relative
compact break equals \(a=i\) by \eqref{calc:134b}. There is no use
here of the statement about \emph{all} self-twists up to \(2e\),
which need not follow from this subgroup argument.

In the compact adaptations of \eqref{calc:140a}, \(n=(s+1)/2>4e\)
suffices. Indeed \(2(n-2e)\ge n,\ 2(n-3e)\ge n-2e\)
and \(n+2e>6e\). In \eqref{calc:140h} the smaller increment \(u\)
of two adapted presentations satisfies \(s>5u\) as soon
as one belongs to the indicated sector. Thus
\(n+\lfloor3u/2\rfloor>4u\) and the same close-root
argument gives intrinsic recovery. In \eqref{calc:144a}--\eqref{calc:146a} the
additional size condition for \(s\le6a+1\) is \(a>1\),
in particular in \eqref{calc:145j} and \eqref{calc:146e}. In fact
\(2w\ge s-1\ge8e\) and oddness of \(w\) give \(w\ge5\).
All other bounds there use \(s>5a,\ a<2e\).
For \(s>6a+1\) use Proposition~\ref{calc:131a} with
\(K=\lceil w/2\rceil\), including \eqref{calc:112a} when \(w=1\).
The scalar moves, inverse and unramified quadratic tests
therefore hold on these sectors as in Proposition~\ref{calc:146h}.

\proofstep{2}{Ramified tests and signed descent}\hypertarget{proofstep:5135027}{} 

Both inequalities are homogeneous under odd tame restriction.
The argument for equal increments in the proof of Proposition~\ref{calcs:D3.50} uses precisely
these scalar comparisons, the tame representatives \eqref{calc:189c}
with \(a<2e\), and \eqref{calc:182a} for the quadratic coefficient.
The transition at \(s=6a+1\) still has both displacement
excesses \(>s/2\). The embedded units and both normalized
references therefore cube by \eqref{calc:189e}. The two-power
descent uses only the strict slope gap. We may thus take
both arithmetic towers, \(I=a/2,\ B=j/2,\ D_0=s/4\)
and \(M=\max(D_0,t,h)\) as in the proof of Corollary~\ref{calcs:D5.1}.

For \(s>2w\) the proof of Corollary~\ref{calcs:D4.8} uses
\(D_0>3I,\ D_0>2B\), with the latter now from
\(D_0>2e\). In Proposition~\ref{calcs:D4.7} the reduction Proposition~\ref{calcs:D3.6} is intrinsic
to Proposition~\ref{calc:131a}; the additional tame cubic at \(s=6a+1\)
still gives the strict range of Proposition~\ref{calcs:D4.7}.
For \(s<2w\) we have \(5I/2<D_0<3I\).
For \(M<3I\) the estimates for equal increments in the proof
of Corollary~\ref{calcs:D5.1} use these inequalities and \(B<I<e\).
For \(M\ge3I\) make two changes in \eqref{calc:212a}.
First \(B\le e<D_0/2<3I/2=A\), sufficient for \eqref{calc:170b}
and the \(d_{\rm av}<0\) case of Proposition~\ref{calcs:D4.7}.
Second, for the scalar second minor compare the polynomials
at scale \(-M\) when \(q\ne0\). The unscaled assertion
\(2D_0-4I>B\) need not hold. Instead the two nonzero
changes in \eqref{calc:144h} have excesses at least
\(2M-4I,\qquad 3M-6I .\)
Both exceed \(4B-M\), since \(M>3B,\ M\ge3I\).
In detail write \(X=qZ\). The polynomials normalized
by \(q^4\) are integral and each reduces to \(Z^4\).
The rational function giving \(qV/\alpha\) has integral
coefficients and denominator invertible in each quotient
algebra, because \(t<M\). Its multiplication matrices
in the two power bases thus agree to the indicated excess.
Restoring the scale gives a second-minor difference
of order \(>2(M-2B)+4B-M=M\). This proves the required
replacement in \eqref{calc:212a}, also at the reference.
All remaining estimates there are unchanged.
Thus the full signed comparison descends in this range.

The primitive quartic exclusion and the classification of
fields failing the intrinsic bounds are not consequences
of this sector argument.

\proofstep{3}{Intrinsic partition for \(8e<s<10e\)}\hypertarget{proofstep:5137332}{} 

Write \(P_F\) for wild inertia. For \(8e<s<10e\)
odd we have obtained the two-sided signed comparison
on the following intrinsic classes, including scalar orbits.
On the compact side, take an adapted presentation of
\eqref{calc:140a}, with least increment $u$.
On the arithmetic side, take an induction with first break $i$,
or with equal increments $a$.
The respective conditions are
\begin{equation}\label{calc:223a}
 u<s/5,\qquad i<s/5\ \text{or}\ a<s/5.
\end{equation}
On the arithmetic side choose a quadratic inducing field of
least break if there is one of break \(<s/5\), and use \eqref{calc:140a}.
This gives either the strict case or an equal-increment
induction at that break. If a quartic of equal increments
\(a<s/5\) is already given, the four character lines at
\(W_F^{s/5}\) are intrinsic as above. In particular no
uniqueness assertion about quadratic self-twists at breaks
\(\ge s/5\) is needed. The compact alternatives are disjoint
and exhaustive within the indicated range by the two adaptations
and the recovery argument. This proves \eqref{calc:223a}.
Together with Proposition~\ref{calcs:D5.2} this gives every imprimitive parameter
for \(5\nmid s\), with inverse on exactly the stated compact
classes. The same separation statement holds above \(10e\)
by Corollary~\ref{calcs:D5.1}, where all classes satisfy the strict inequality.
\end{proof}

\subsection{A single projective break and marked inversion}

\begin{proposition}[A single projective break on the arithmetic complement]\label{calcs:D5.5}
Let \(Y\) be an irreducible four-dimensional representation of
\(W_F\) of odd Swan conductor \(8e<s<10e\), and put \(r=s/5\).
Write \(P_F\) for wild inertia, \(\overline Y\) for the
projectivization of \(Y\), and \(W_F^r\) for the closed upper
ramification group at \(r\). The following conditions are equivalent.
\begin{enumerate}
\item \(Y\) lies outside the arithmetic classes in \eqref{calc:223a}.
\item The restriction of \(Y\) to \(W_F^r\) is irreducible.
\item The group \(\overline Y(P_F)\) is isomorphic to
\((\mathbf Z/2)^4\), its only positive break is \(r\), and
the scalar commutator pairing is perfect.
\end{enumerate}
The equivalence includes the imprimitive cases of equality.
If \(5\nmid s\), every representation satisfying these conditions
is primitive of tame index five.
\end{proposition}
\begin{proof}

\proofstep{1}{Restriction at a common quadratic break}\hypertarget{proofstep:5140135}{} 

Let \(P/K\) be ramified quadratic of odd break \(j<2e_K\)
and let \(\tau\) be its involution. Every quadratic character
of \(P\) of break at most \(j\) descends from a quadratic
character of \(K\) of break at most \(j\) after unramified
quadratic extension of both fields, with characters pulled
back by the norm. To see this, the groups of quadratic characters
of break at most \(j\), including the unramified characters,
have order \(2q^{(j+1)/2}\) over both fields, where \(q=|k_K|\).
Indeed for either field \(M\), a square in \(U_M^1\) has the
form \((1+x)^2\) with \(x\in\pp_M\). Its first nonzero grade
below \(2e_M\), if any, is \(2v_M(x)\), and every digit at
such an even grade occurs since squaring is bijective on the
residue field. Thus each odd grade through \(j\) contributes
\(q\) and each even grade contributes one. The factor two is
the uniformizer choice. At the break, restriction has kernel
generated by the character of \(P/K\), so its image has
index two. For a
uniformizer \(\pi\) of \(P\), its image is exactly
\begin{equation}\label{calc:224b}
\fitmath{.86\linewidth}{\xi(\tau\pi/\pi)=1 .}
\end{equation}
The norm gives necessity. Evaluation is nontrivial since
\(\tau\pi/\pi\) has exact odd unit grade \(j\) and cannot
be a square modulo \(U_P^{j+1}\). This proves sufficiency
by the index. Over the unramified quadratic extension the
same test on the pullback evaluates on \((\tau\pi/\pi)^2\)
and is therefore trivial. A character of exact positive
break \(j\) retains that break and so must its descent.

\proofstep{2}{Reduction to an inducing line}\hypertarget{proofstep:5141463}{} 

Either induction in \eqref{calc:223a} is reducible on \(W_F^r\).
For a quadratic induction this group preserves both blocks,
and for equal increments it preserves the four lines by
\eqref{calc:140e}. The last condition implies
irreducibility there. Indeed the sixteen lifts have distinct
characters under conjugation by the lifts, so span the full
matrix algebra. For a primitive quartic the projective
condition follows from \eqref{calc:129a}.

Suppose now that \(Y\) is imprimitive and outside \eqref{calc:223a}.
By Proposition~\ref{calcs:D5.2} we have \(5\mid s\), since a common increment
has integral triple. After a finite tame extension \(K/F\)
of ramification index \(t\) put \(j=tr\). We shall choose \(K\) so that there is a
biquadratic extension \(L/K\) with unique break \(j\)
and a character \(\theta\) of \(L^\times\) satisfying
\begin{equation}\label{calc:224c}
 Y|_{W_K}\simeq\Ind_{L/K}\theta,\qquad \Sw_L\theta=2j.
\end{equation}
If there is no quadratic inducing field, take the maximal
tame field of the quartic normal closure as in \eqref{calc:222c}
at \(a=r\). Otherwise take a quadratic inducing field
\(P/F\) of least break \(r\) and write its relative block
as \(V\), of Swan \(3r\). For imprimitive \(V\) the least
relative inducing break is at most \(r\) by the rank-two
bound preceding Proposition~\ref{calcs:D2.16}, applied with
\(S=3r\). A smaller
break descends by the restriction bijection below \(r\)
and gives a smaller quadratic self-twist of \(Y\).
For primitive \(V\) use the tame extension of \eqref{calc:222b}.
The projective four-group over \(PK\) has sole break \(j\)
by \eqref{calc:129a}, so any of its three quadratic fields induces
the block. In both cases there is now a tower of two
quadratic extensions, each of break \(j\). All restrictions
remain irreducible by irreducibility on wild inertia.
Apply \eqref{calc:224b} to the upper quadratic character over \(PK\),
enlarging \(K\) unramified. The tower is now biquadratic
over \(K\). Both choices of descent have break \(j\)
since the restriction has that break, so all three
nontrivial characters have break \(j\). The induction
conductor formula gives \eqref{calc:224c}.

\proofstep{3}{Recovering the full projective image}\hypertarget{proofstep:5143616}{} 

For each nonidentity \(\sigma\) of \(L/K\) the quotient
\(\lambda_\sigma=\theta^\sigma/\theta\) has exact Swan \(j\)
by \eqref{calc:129b}. On units it is invariant under \(\sigma\),
since their change has order at least \(j+1\), and it
is inverted under \(\sigma\). Thus its square is unramified.
As \(\lambda_\sigma\) itself need not yet have been shown
quadratic, observe that for a uniformizer \(\pi_L\),
\begin{equation*}
\fitmath{.987\linewidth}{\lambda_\sigma(\pi_L)^2
    =\theta\big((\sigma\pi_L/\pi_L)^2\big).}
\end{equation*}
The square of the unit on the right has grade at least
\(2j\), and its fourth power has grade \(>2j\), since
\(j<2e_K<e_L\). Hence the three quotients become quadratic
after an unramified quadratic extension. They remain distinct
by wild irreducibility. Apply \eqref{calc:224b} successively through
the two quadratic steps, enlarging unramified as needed.
Each quotient becomes the restriction of a quadratic
character of \(K\) of break \(j\).

Each descent fixes \(Y|_{W_K}\) by twisting \eqref{calc:224c}.
Multiplying the four descents, including the trivial one,
individually by the four characters of \(L/K\) gives
sixteen distinct quadratic self-twists. All fifteen
nonidentity ones have break \(j\), by restriction for
those nontrivial on \(W_L\). Their intertwining lines
exhaust \(\End(Y)\) by dimension. Their
characters therefore form the whole self-twist group,
and the projective image of \(W_K\) is its full dual,
since the conjugation representation is faithful on the
projective image. Already \(W_K^j\) surjects onto this
dual, since no nontrivial character becomes trivial there.
The commutator pairing is perfect by Schur's lemma.
Finally \(W_K^j=W_F^r\) and \(P_K=P_F\), which proves the equivalence.
The unramified changes above recover a projective image.
They require no descent of a sign through an even degree.
\end{proof}

\begin{proposition}[The displaced scalar comparison at the common break]\label{calcs:D5.6}
Suppose \(s=5j\) is odd and \(8e<s<10e\). Let \(D/F\) be an
equidistant quartic extension of increment \(j\) and let
\(\theta\) be a character of \(D^\times\) of Swan conductor
\(2j\). Choose an ordinary coefficient \(\beta\) of grade
\(-s\) for \(\theta\) on \(U_D^{j+1}\). If \(\gamma\) is a
root of the polynomial \(P_*=P+C_2X^2-C_4X\) of
\eqref{calc:144b}, there is a compact label at \(\gamma\)
for which the central character equals \(\det(\Ind_{D/F}\theta)\)
and the signed local factors agree with those of \(\Ind_{D/F}\theta\)
for characters and for tests induced from the unramified
quadratic extension. The least increment of this presentation
is at least \(j\), even if the leading term of the derivative cancels.
\end{proposition}
\begin{proof}
The coefficient \(\beta\) exists by trace duality for the raw
trace character. We use \(D_2,D_4\)
of \eqref{calc:144b} and
\begin{equation*}
\fitmath{.987\linewidth}{P=N_D(X-\beta),\qquad P_*=P+C_2X^2-C_4X,\qquad
 C_i=N_D(D_i),\qquad P_*(\gamma)=0,\quad D_*=F[\gamma].}
\end{equation*}
Here \(j\) is odd and \(3\le j<2e\). We work with the
specified inducing pair throughout. We treat independence of the inducing pair and the inverse on classes below.

\proofstep{1}{Localization and the two leading changes}\hypertarget{proofstep:5147449}{} 

We retain the notation of \eqref{calc:144a}--\eqref{calc:144i} with \(u=j\). The bounds
for \(B>s\) are unchanged. At \(B=s\) one has
\begin{equation*}
\fitmath{.987\linewidth}{J=j+1,\quad L'=j,\quad I=(3j+1)/2,\quad L=(j+1)/2 .}
\end{equation*}
Thus \(2L=J,\ 4L+3j>s,\ 2L+L'+3j>s\).
The terms of \eqref{calc:144e} on the residual group have the same
bounds, in particular \(6L+2j>s,\ 5L+3j>s\). The mixed
increments against \(L'\) have strictly positive margin,
including \(2L+2L'+2j>s\). In \eqref{calc:144f}--\eqref{calc:144i} the bounds
\(a_0=j/2,\ b_0=3j/4\) can be replaced by their ceilings
in every lower-branch estimate for \(a_t,b'_t\). This gives
strictness also for \(4a_0+4j,\ 4b_0+2j,\ 6a_0+2b_0+2j\)
where needed and for \(a_0+2b_0+3j>s\). The argument of
\eqref{calc:144d} for the second mixed term still has
\(\partial Y\ge-5j/4>-3j/2\). Thus the scalar prescription
on endpoints is unchanged. It requires
\begin{equation}\label{calc:225b}
\fitmath{.86\linewidth}{\Lambda(\gamma+t)=\frac{\theta(\beta+t)}
                   {r_0(\beta+t)\mathcal R(t)},\qquad
 \Lambda|_{F^\times}=\theta|_{F^\times}/\Delta_D .}
\end{equation}
Here \(r_0\) is the formal Gaussian character \eqref{calc:107c} and
\(\mathcal R\) denotes the values \eqref{calc:144i}, with
\(\mathcal R(0)=1\). The formal-offset argument still applies
since \(Q\) is trivial at \(j+1\) and hence on the matrix
midpoint. The polynomial displacements have excesses
\(\ge 2j,3j\), now with equality allowed. The Newton polygon
gives a totally ramified quartic by coprimality of \(s,4\).
The translated polynomial at \(\gamma\) has coefficients of
degrees one, two and three of excess at least \(3j,2j,3j\)
by \eqref{calc:144h} and \(4e>2j\). This gives the least-increment bound.

To construct \eqref{calc:225b}, identify only the unit groups of
\(D,D_*\) modulo grade \(2j+1\) by power-basis substitution.
This is multiplicative. In reducing a product of two units,
each term involving a positive power of the variable has
positive weight, because the four basis grades are distinct
modulo four. The reduction error therefore has grade \(>2j\).
Likewise inversion of a unit commutes with substitution at
this precision. Every normalized endpoint \(1+t/\beta\)
or \(1+\beta/t\) of positive increment transfers to its
counterpart, by the same estimate (use the formula for
\(\beta^{-1}\) from \(P\)). In general this reasoning does
not identify the fourth powers of the two generators.

\proofstep{2}{The formal character on the top unit grade}\hypertarget{proofstep:5149968}{} 

The formal character \(r_0\) kills \(U_D^{2j+1}\) by \eqref{calc:118c}
and the odd-line bound \(k-2j\) in \eqref{calc:144a}. For missing even
grades above \(2j\) the adjacent odd grade still exceeds
\(2j\). Its value at the top grade is
\begin{equation}\label{calc:225c}
\fitmath{.86\linewidth}{r_0(1+g(\beta))=\psi_F(Cg_2),\quad
        C=E(D_2\beta),\qquad \partial g(\beta)\ge2j .}
\end{equation}
Indeed the proof of \eqref{calc:145e} here needs only \(k=2j\),
so \(k-1>j\). Translation at \(J=j+1\) leaves the coset
modulo grade \(j\) of \eqref{calc:145g}. The extra phase at grade
\(k-1\) is constant there since \(k-1-j>0\), and its
value at centre zero is one. The scaling and denominator
errors after \eqref{calc:145g} all have positive margin, including
\(2k-1>2j\). This proves \eqref{calc:225c}.

For \(\mathcal R\) use unit lists, taking the quotient at
zero on the lower line and dividing by the ground factor
on the upper line. On a relation modulo grade \(2j+1\)
the three coefficients in \eqref{calc:144j} now vanish through
grade \(2j\). In fact each unit line, evaluated at
\(\beta(1+U)\), has constant leading term one, with
all nonconstant terms of positive weight. For the inverse
variable, compute the series of \((\beta(1+U))^{-1}\)
by the reciprocal polynomial for \(\beta^{-1}\) through
degree three in \(U\). The discrepancy from the actual
reciprocal gains \(2j\) by the translated polynomial and
is multiplied by a positive increment. Products of
positive increments have the same strict gain upon
reduction by \(P\), by \eqref{calc:144j}. Equivalently one may
clear unit denominators first. Thus if the unit list
represents \(1+g(\beta)\) modulo \(U_D^{2j+1}\), with
\(\partial g(\beta)\ge j+1\), its first three coefficients
agree through grade \(2j\) with those of
\begin{equation*}
\fitmath{.987\linewidth}{\frac{1+g(\beta(1+U))}{1+g(\beta)} .}
\end{equation*}
Here and below \(\deg g\le3\). In particular \eqref{calc:145c} holds
with error of grade \(>2j\).

In \eqref{calc:144n} the bounds for \(B_\Sigma,Y_\Sigma\) and the
sum of the cubic arguments in \eqref{calc:145a} are strict by
\(s+J>6j\). For \(W=\beta e_2(U)+e_2(V)\) the two
fourth-power substitutions in \eqref{calc:144k} have errors of grade
\(>2j\) after scaling. Indeed both \(T_i^3(1-T_i)\)
and \(T_i(1-T_i)^3\) have positive grade, and
\(\partial 2>2j\). Thus \(\partial(W^4-g_2)>2s+2j\)
by the elementary identity of \eqref{calc:144l} and the improved
\eqref{calc:145c}. Also \(b_{g_2}^4-g_2\) has grade \(>2s+2j\)
since \(\partial g_2\ge 2s+J\). Hence
\(\partial(W-b_{g_2})>3j\), precisely the strict
bound needed after multiplication by \(D_4^2\).
The evaluation in \eqref{calc:145b} gives
\begin{equation}\label{calc:225d}
\fitmath{.86\linewidth}{\mathcal R(1+g(\beta))=\psi_F(-C_4g_2)
                         \qquad(\partial g(\beta)\ge j+1).}
\end{equation}
In particular every unit relation modulo \(2j+1\) has
value one. Ground units are assigned one. The two unit
lines and ground units generate the quotient by \eqref{calc:107q}.
Thus \(\mathcal R\) defines a character there. Transport
\(\theta/(r_0\mathcal R)\) on units to \(D_*\) by the
unit isomorphism above.

\proofstep{3}{The fourth-power relation}\hypertarget{proofstep:5153191}{} 

Put \(z=\varpi_F^{-j}\), write \(\mathbf k\) for the
residue field and normalize the residue character of
\(\psi_F\) as \(x\mapsto(-1)^{\Tr_{\mathbf k/\mathbf F_2}(\lambda x)}\).
For \(P=X^4+p_3X^3+p_2X^2+p_1X+\nu\) use the following residues
(including zero for a strictly deeper term).
\begin{equation*}
\fitmath{.987\linewidth}{n=\overline{\nu/z^5},\qquad b=\overline{p_1/z^3},\qquad
 a=\overline{p_2/z^2},\qquad
 d=\overline{D_2 z^2/\beta^2},\qquad
 k=\overline{D_4 z^3/\beta^3}.}
\end{equation*}
Here \(nb\ne0\). Indeed at excess \(3j\) the odd derivative
term can only be \(p_1\), since \(s\not\equiv3j\bmod4\).
In \eqref{calc:144b} test \(D_2\) on \(x\beta/z\) and \(D_4\) on \(x\)
for ground integral \(x\). The leading trace of \(\beta^3/z^3\)
is \(b\), so
\begin{equation*}
\fitmath{.987\linewidth}{\lambda b d=(\lambda a)^{1/2},\qquad
 \lambda b k=\lambda^{1/4},\qquad
 c:=\overline{C/z^3}=d^2an .}
\end{equation*}
For the last identity take the six products of pairs of
conjugates of \(\beta\). Their first three elementary
coefficients are \(p_2,\ p_3p_1-\nu,\ p_3^2\nu+p_1^2-2p_2\nu\).
Newton's third identity gives
\[
 E(\beta^3)=p_2^3-3p_2(p_3p_1-\nu)
                    +3(p_3^2\nu+p_1^2-2p_2\nu).
\]
Only \(3p_2\nu\) can contribute after division by \(z^7\)
and reduction, since \(v_Fp_3\ge-j/2\),
\(v_Fp_2\ge-2j\) and \(v_Fp_1=-3j\). Its residue is \(an\). Errors in \(D_2\) of higher grade
do not contribute by the polar and pure estimates of \eqref{calc:144b}.
Consequently
\begin{equation}\label{calc:225e}
\fitmath{.86\linewidth}{\delta a=\overline{C_2/z^2}=\frac{a^2n^2}{\lambda^2 b^4},
 \qquad
 \delta b=\overline{C_4/z^3}=\frac{n^3}{\lambda^3 b^4},
 \qquad c=\frac{a^2 n}{\lambda b^2}.}
\end{equation}
Prescribe \(\Lambda(\gamma)=\theta(\beta)/r_0(\beta)\)
and the ground value of \eqref{calc:225b}. Since the quotient of
the value groups has order four, the single consistency
test is the unit \(\gamma^4/(-\nu)\). Its image in \(D\)
is \(1+g(\beta)\) with \(g_2=(p_2+C_2)/\nu\), of increment
at least \(2j\). Compared with \(\beta^4/(-\nu)\) the
only additional term through grade \(2j\) is \(C_2\beta^2/\nu\).
By the ordinary law of \(\theta\) and \eqref{calc:225c} the change
in \(\theta/r_0\) has sign with absolute trace argument
\(\lambda(b+c)\delta a/n\). By \eqref{calc:225d} the supplementary
sign on the unit has argument \(\lambda\delta b(a+\delta a)/n\).
Both traces vanish separately. In fact
\begin{equation}\label{calc:225f}
\fitmath{.86\linewidth}{\begin{aligned}
 \lambda(b+c)\delta a/n&=x+x^2,& x&=a^2n/(\lambda b^3),\\
 \lambda\delta b(a+\delta a)/n&=y+y^2,& y&=an^2/(\lambda^2 b^4).
 \end{aligned}}
\end{equation}
This proves consistency, hence \eqref{calc:225b} on all endpoints.
Put \(n=(s+1)/2\). On the intersection \(U_{D_*}^n\)
with the matrix group \(1+\frP^n\), the field label is trivial
since \(n>2j\), and the trace phase is trivial since
\(-s+n+w_{D_*}>0\). Thus the field label extends by
\(1+X\mapsto\psi_F(\tr(\gamma X))\) on \(1+\frP^n\),
as the field normalizes this group and fixes its character. The signed comparison
now follows from \eqref{calc:144g}--\eqref{calc:144i}, including the norm ratio
at \(-t\), and the centre gives the determinant.

\proofstep{4}{Unramified quadratic induction}\hypertarget{proofstep:5155937}{} 

Under unramified quadratic extension the dual representatives
are unchanged by the trace argument of \eqref{calc:144m}. The formal
part obeys \eqref{calc:110a} with the embedded offset by \eqref{calc:144m}.
For the supplementary part use \eqref{calc:144n} on conjugate
unit endpoints. Compare their product with a ground
unit list modulo grade \(2j+1\). The argument for \eqref{calc:225d}
applies to this invariant list. In particular the sums
and the two polar terms have the required precision in
the ground field itself. This proves that the unit
supplement pulls back by the norm, using \eqref{calc:144m} for
the polar of \(Q\). The unit identification commutes
with conjugation and multiplication. On \(\gamma\) use
\eqref{calc:225b} at zero and \eqref{calc:110a} on \(\beta\). Thus the new
label is exactly the unramified sign times norm pullback
on the compact field, as in \eqref{calc:144n}. This proves the comparison for the unramified quadratic tests. The proof does not require
\(\overline{(p_1-C_4)/z^3}\ne0\).
\end{proof}

\begin{remark}[Marked inversion without a self-twist input]\label{calcs:D5.7}
The marked inverse requires only the coefficient bounds and
the intrinsic residues of an ordinary presentation above \(j\).
One can define \(V\) by the additive polynomial in
\eqref{calc:226b} before identifying its roots with self-twists.
The pairing and the adjoint in \eqref{calc:227b}--\eqref{calc:227c}
then give the fifteen planes used in Proposition~\ref{calcs:D5.11}.
Once Proposition~\ref{calcs:D5.14} is proved, lower scalar equivariance and
injectivity identify the self-twist groups whenever there is
a stable plane. Indeed a scalar twist preserves the projective
action, and a self-twist has height below \(s/4\) by the
nonintegral minimum slope. This argument applies over an
unramified splitting field as well. The following calculation
gives the individual compact characters directly.
\end{remark}

\begin{proposition}[Self-twists on the complementary compact classes]\label{calcs:D5.8}
Let an adapted compact quartic have odd minimum Swan
\(8e<s<10e\) and least increment at least \(s/5\).
When \(s=5j\) with \(j\) odd, use a presentation whose
increments are at least \(j\) and whose label is ordinary
above grade \(j\). Its self-twist group is identified by
the leading coefficient with the rational roots of the
separable degree-sixteen additive polynomial
\eqref{calc:226b}. Every nonidentity self-twist is quadratic
of break \(j\), and all sixteen occur after a sufficiently
large unramified extension with the norm label. When
\(5\nmid s\), the original compact class has no nontrivial
self-twist.
\end{proposition}
\begin{proof}
Write \(u\) for the least increment. First take the scale
\(s=5j,\qquad 8e/5<j<2e,\qquad j\ \text{odd}.\)
Write \(\partial=4v_F\), \(D=F(\beta)\), \(\partial\beta=-5j\),
and let \(\Lambda\) be the field label. It suffices that
all three increments be at least \(j\) and
\(\Lambda(1+y)=\psi_D(\beta y)\qquad(\partial y>j).\)

\proofstep{1}{Coefficient bounds and exclusion of larger self-twists}\hypertarget{proofstep:5163591}{} 

We use the notation
\begin{equation*}
\fitmath{.987\linewidth}{P(X)=X^4-c_3X^3+c_2X^2-c_1X+c_0=N_{D/F}(X-\beta),
 \qquad E(y)=e_{2,D/F}(y).}
\end{equation*}
The wild different \(w\) is at least \(3j\), and the odd
minors of \(y\) gain \(w\) on their natural orders.
We have \(\partial E(y)\ge 2\partial y+2j\). Indeed all
conjugates differ from \(y\) by terms of relative grade at
least \(j\), by the valuation basis. In expanding the sum
of pairs the constant term gains \(4e>2j\), the linear
term uses \(\Tr y-4y\), and the differences
already give the bound in degree two. Consequently
\begin{equation*}
\fitmath{.987\linewidth}{v_F c_0=-5j,\qquad v_F c_1\ge-3j,\qquad
  v_F c_2\ge-2j,\qquad v_F c_3\ge-j/2 .}
\end{equation*}
For a quadratic character \(\kappa\) of positive break \(B\le2e\)
use an ordinary coefficient \(a\) with \(v_Fa=-B\). In
the unramified case put \(B=0,\ a=0\). The twisted
presentation is \((D,\beta+a,\Lambda\kappa_D)\), where
\(\kappa_D=\kappa\circ N_{D/F}\). Indeed \(n=(5j+1)/2>4e\)
suffices for the determinant calculation of \eqref{calc:135c}.
If \(B>j\) its label is ordinary for \(\partial y>2B-j\).
Indeed the second, third and fourth terms of the norm increment
have grades \(>4B\), and the trace has grade
\(>2B-j+3j>2B\), so only the trace remains at coefficient
\(a\).

If this were a self-twist the two ordinary labels above
\(2B-j\) would force polynomial agreement to excess
\(5j-(2B-j)=6j-2B\). Indeed apply \eqref{calc:111c} through ordinary
precision and the two comparisons of \eqref{calc:140h}, ending at
\(n-\alpha=2B-j+1\), with
\(0\le\alpha\le\lfloor3j/2\rfloor\). Their trace errors
are positive by \(n>4e\) as in Proposition~\ref{calc:223}. For the normalized
uniformizer \(b=\varpi^k\beta^{\pm1}\) and its translate
\(b'\) from \(\beta+a\), the relative distance has exact
grade \(5j-4B<j\), strictly less than all three increments.
Hence the actual excess of \(p_b(b')\) is
\(4(5j-4B)<6j-2B\), impossible.

\proofstep{2}{The character controlling the scalar ratios}\hypertarget{proofstep:5165558}{} 

Now take \(B\le j\). For \(x=f(\beta)\ne0\) of degree
at most three put \(T(x)=\beta f'(\beta)/x\) as in \eqref{calc:130h}.
Write \(L(y)=[\beta^3]y\) in this basis. Define
\begin{equation*}
\fitmath{.987\linewidth}{G_a=a^4+a^2 P^{[2]}(\beta),\qquad
 P^{[2]}(X)=6X^2-3c_3X+c_2,\qquad
 \tau_a(x)=\psi_F\big(L(G_a T(x))\big).}
\end{equation*}
This is a quadratic character trivial on \(F^\times\),
\(\beta\) and \(U_D^{j+1}\). In fact
\(\partial L(y)\ge\partial y+15j\),
\(\partial G_a\ge-16j\), and the logarithmic product rule
of \eqref{calc:130h} has precision \(w\ge3j\). Thus the needed grade
is at most \(j\), and multiplication by two kills the phase.
For each ground \(t\ne0\), polynomial division gives exactly
\begin{equation*}
\fitmath{.987\linewidth}{L(G_a T(\beta+t))=
       \frac{t(a^4+a^2 E(\beta+t))}{P(-t)} .}
\end{equation*}
Indeed \(L(G_a)=0\) and \(L(g(\beta)/(\beta+t))= -g(-t)/P(-t)\) for \(\deg g\le3\).

The necessary and sufficient conditions for a self-twist are
\begin{equation}\label{calc:226a}
\fitmath{.86\linewidth}{{\kappa_D|_{U_D^1}=\tau_a|_{U_D^1},\qquad
       \kappa_D(\beta+a)\,\Lambda(1+a/\beta)=\psi_D(a).}}
\end{equation}
To verify this use \eqref{calc:135c} for every scalar coefficient \(t\)
of height \(h>0\), with \(t=0\) for the remaining tests.
Put \(H=\max(5j,4h),\ d=|5j-4h|,\ x_t=a/(\beta+t)\).
Here \(\partial x_t=H-4B\ge j\). The trace, second and
fourth minors of \(x_t\) reach grades \(>2h\), and the
third exceeds \(4h\), by the gains above. The scalar on
the norm is therefore ordinary, with exponent
\(t(\Tr x_t+E(x_t)+N x_t)\).
In the upper order \(x_t\) has grade \(>j\), and
\(\kappa_D(1+x_t)=1\). The trace cancels against the
ordinary label and \(\psi_D(a)\). In the lower order
divide by the ratio at zero, using
\(\partial(x_t-x_0)\ge j+d\). The trace remainder has
argument \(t x_t x_0/(1+x_0)\), of grade at least
\(-3j+d>-w\). Thus in either order the second and fourth
minors contribute exactly \(\tau_a(\beta+t)\).
The remaining quadratic factor evaluates at \(1+t/\beta\)
below and \(1+\beta/t\) above, using \(\kappa(t^4)=1\)
and \(\kappa_D(U_D^{j+1})=1\). These probes cover all
leading residues in odd grades through \(j\), and quadratic
characters are determined by these grades since every even
grade through \(j\) is supplied by squares. This proves the
equivalence with all scalar ratios being one.
Conversely the uniformizer polynomial comparison now has
excess at least \(4j\ge n\) by the same four distances.
Indeed the normalized translate differs by relative grade
at least \(j\), so every factor has grade at least \(1+j\).
Identifying the two power bases, the companion matrices
therefore differ in grade at least \(1+4j\). Scaling back,
with inversion if needed, gives coefficient difference of
grade at least \(-5j+4j\ge1-n\). The ordinary matrix
characters coincide by trace duality, and the extended groups
coincide since substitution on each nonzero field element
has relative error in grade at least \(n\) in the chain.
Restrict the transported type anew to the original field.
At this fixed coefficient the scalar formulas, now equal,
identify the labels on \(\beta\) and all scalar endpoints.
The centres coincide since \(\kappa^4=1\). Generation by
these elements and the ground field gives the actual self-twist.

\proofstep{3}{The leading equation and its unique lift}\hypertarget{proofstep:5168243}{} 

On \(U_D^d\), \(1\le d<j\), the norm induces an
isomorphism on grade \(d\) to the ground grade \(d\).
Only the fourth term survives there, a nonzero multiple
of the fourth power. At \(d=j\) the other terms may also
survive. If \(B<j\), then
\(\partial G_a\ge-16j+8(j-B)\), so \(\tau_a\) is trivial
on grade \(B\). Thus no positive smaller break is possible,
and a nontrivial unramified quadratic fails the zero test.

Take \(B=j\) and fix a uniformizer \(\varpi\). Put
\begin{equation*}
\fitmath{.987\linewidth}{\begin{gathered}
 C_0=\overline{\varpi^{5j}c_0},\quad
 C_1=\overline{\varpi^{3j}c_1},\quad
 C_2=\overline{\varpi^{2j}c_2},\quad A=\overline{\varpi^j a},\\
 \psi_F(x)=(-1)^{\Tr_{k/\mathbf F_2}(\lambda\bar x)}
 \quad(x\in\OO_F),\qquad \nu=\lambda/C_0 ,
 \end{gathered}}
\end{equation*}
where \(k\) is the residue field.
Test the first condition of \eqref{calc:226a} at \(1+t/\beta\),
\(v_Ft=-j\), and write \(T_0=\overline{\varpi^j t}\).
The norm is \(P(-t)/c_0\) and \(P(-t)/c_0\equiv1\)
modulo the maximal ideal. The \(c_3t^3\) term gains
\(j/2\), and \(E(\beta+t)\) agrees with \(c_2\) above
order \(-2j\). Thus the condition is
\begin{equation*}
\fitmath{.987\linewidth}{\Tr_{k/\mathbf F_2}
 \big(\nu\{A T_0^4+A C_2 T_0^2+
           (A C_1+A^4+A^2 C_2)T_0\}\big)=0
                    \qquad(T_0\in k).}
\end{equation*}
By trace duality and fourth powering, this is exactly
\begin{equation}\label{calc:226b}
\fitmath{.86\linewidth}{{\nu^4(A^{16}+C_2^4A^8+C_1^4A^4)+\nu^2 C_2^2 A^2+\nu A=0 .
 }}
\end{equation}
Its derivative is \(\nu\ne0\).

For every nonzero root choose any quadratic unit character
of height \(j\) with the prescribed top digit. This is
possible by the square filtration, since \(j<2e\) is odd.
Having achieved \eqref{calc:226a} on \(U_D^{d+1}\), descend one grade.
Even \(d\) is automatic by squares. At odd \(d<j\) vary
the ground character by a quadratic of break at most \(d\).
Its coefficient can be added to \(a\), still ordinary on
the required subgroup. This does not change \(\tau_a\)
on \(U_D^d\), since the relative gain in the bound for \(G_a\)
is at least \(4(j-d)>j-d\). The norm isomorphism at
grade \(d\) therefore gives exactly one choice of digit.
The character \(\tau_a\) is also independent of the choice
of ordinary representative, by the same estimate with
\(d=\lfloor j/2\rfloor\). Thus there is a unique quadratic
unit character satisfying the first condition.

The second condition determines precisely one of the two
unramified choices, since \(v_F N(\beta+a)=-5j\) is odd.
Indeed \(\psi_D(a)=1\), and
\begin{equation*}
\fitmath{.987\linewidth}{\Lambda(1+a/\beta)^2
   =\psi_D(2a+a^2/\beta)
   =\psi_F(a^2 c_1/c_0)=1 .}
\end{equation*}
The last equality is the top trace equation with \(T_0=A\).
Together with the trivial character at \(A=0\), this proves
the claimed bijection. Every self-twist has order dividing
four by the central character. A quartic one would have
height \(<5j/4\) by the minimum slope, while its square
would be trivial on \(U_F^j\) since \(\min(2j,j+e)>5j/4\).
This excludes order four as well.

\proofstep{4}{Tame scaling to \(j=rs/5\)}\hypertarget{proofstep:5171431}{} 

For the original compact class \(3u\) is integral, so
\((s+1)/2-\lfloor3u/2\rfloor\le\lfloor s/5\rfloor+1\)
by rounding. Thus its label is ordinary for
\(\partial y>s/5\). Take a tame extension of ramification
index \(r=5/\gcd(5,s)\), and any further finite unramified
extension. We use the embedded coefficient, the trace additive
character and the norm pullback of the field label. The
quartic and ground valuations scale by \(r\) on embedded
elements, and the increments scale by \(r\) by the normalized
uniformizer argument of the proof of Proposition~\ref{calcs:D3.50}. The ordinary law persists
above grade \(j=rs/5\) because the higher terms of the tame norm
have original grade \(>2s/5\ge s-w\), and its trace
has grade \(>s/5\). This gives a genuine compact type.
Over an unramified extension the coefficients in \eqref{calc:226b}
remain embedded, including \(\lambda\) by trace transitivity.
A finite residue extension therefore realizes all sixteen roots.
For \(5\nmid s\) both \(C_1,C_2\) vanish by their valuation
classes, leaving \(\nu^4 A^{16}+\nu A=0\).
This calculation uses the displayed compact lift only. It
makes no assumption on automorphic base change.

The leading equation is independent of the adapted
presentation. Indeed in the original scale write \(z=s/5\).
The ordinary label above grade \(z\) gives polynomial
agreement to excess \(s-\lfloor z\rfloor\ge4z\) by \eqref{calc:140h}
through the pairing step, with shift
\(n-1-\lfloor z\rfloor\le3e\). Inverting or scaling the
uniformizer preserves this excess by \eqref{calc:143a}. After extension
the excess is at least \(4j\), whereas the three residues
\(C_0,C_1,C_2\) use only excesses \(0,3j,2j\).
For a Galois tame extension with uniformizer \(\varpi\),
the action on the self-twists corresponds to
\begin{equation*}
\fitmath{.987\linewidth}{A\longmapsto
          \overline{(\varpi/\sigma\varpi)^j}\,\sigma A .}
\end{equation*}
This follows by applying \(\sigma\) to the ordinary coefficient,
since both the lifted compact data and the trace character
are invariant. For \(5\nmid s\) tame inertia acts through
a faithful scalar of order five.

In fact if \(5\nmid s\), the original compact class has
no nontrivial self-twist. Run the two exclusions above
directly with \(z=s/5\) in place of \(j\). For \(B>z\)
end the comparison at grade \(\lfloor2B-z\rfloor+1\).
Its shift is at most \(3e\) and the excess is at least
\(6z-2B>4(5z-4B)\). For \(B<z\), the scalar quotient
argument still gives \eqref{calc:226a}, with tests through
\(\lfloor z\rfloor\). On grade \(B\) the norm is bijective
and the character \(\tau_a\) trivial by the strict gain
\(7(z-B)\). This excludes quadratic characters, hence
all nonidentity twists.
\end{proof}

\section{The critical coefficient map and the choice of plane}\label{sec:group-D5.9}\runningguide{Part \thepart\quad\S\thesection\qquad The critical coefficient map and the choice of plane}

We first invert the coefficient map at a fixed plane. Scalar
variation will then allow us to compare two such choices and to
descend the construction under unramified extension.

\subsection{Lifting the plane and constructing the inverse}

\begin{proposition}[The critical coefficient map and its inverse planes]\label{calcs:D5.9}
At odd \(s=5j\) with \(8e<s<10e\), the leading
arithmetic-to-compact coefficient map is \eqref{calc:227a},
including the change that makes the compact label ordinary.
It has fifteen distinct geometric inverse choices with
\(b\ne0\), in a Galois-equivariant bijection with the
Lagrangian planes of \eqref{calc:227b}. A rational inverse
exists precisely when a Lagrangian plane is stable under
residue Frobenius; the fifteen choices need not all split
over the ground residue field.
\end{proposition}
\begin{proof}
Keep \(s=5j,\ 8e<s<10e\) and the notation of \eqref{calc:225e}.
On the compact side use a presentation ordinary above grade
\(j\) and write \(n,A,B\) for the residues of the constant,
quadratic and linear coefficients, divided by \(z^5,z^2,z^3\)
respectively. Put \(\rho=\lambda/n\). Thus \(A,B\) here
are \(C_2,C_1\) of \eqref{calc:226b}. The variable for a self-twist
digit will be \(X\). The leading map of Proposition~\ref{calcs:D5.6} is
\begin{equation}\label{calc:227a}
\fitmath{.86\linewidth}{{\begin{aligned}
 &n\longmapsto n,\qquad A=a+\alpha,\qquad B=b+\delta+c,\\
 &\alpha=\frac{a^2}{\rho^2 b^4},\qquad
 \delta=\frac{1}{\rho^3 b^4},\qquad c=\frac{a^2}{\rho b^2}.
 \end{aligned}}}
\end{equation}
In particular \(B\) includes the change required to make
the compact label ordinary.

Indeed at grade \(2j\) the discrepancy of \eqref{calc:225b} from
the ordinary law is \(\psi_F(-Cg_2)\), by \eqref{calc:225c}--\eqref{calc:225d}
and the power-sum identity \eqref{calc:145d}, which only uses
\(s+J>6j,\ 4e>2j\). It is trivial above \(2j\).
We use \eqref{calc:116b}--\eqref{calc:116e} in the basis \(1,\gamma,\gamma^2,\gamma^3\)
of grades \(0,-s,-2s,-3s\). The proof is identical using
these four distinct residue classes. A last-column change
\(V\) of excess \(W\ge3j\), i.e.
\(\partial V(\gamma)\ge-4s+W\), changes the multiplication
matrix by order \(\ge-s+W\). Products in the trace error
have grades at least \(-s+2W+J,\ -s+W+2J>0\) on
\(J=j+1\). Here the pairing is simply
\(-[\gamma^3](V(\gamma)g(\gamma))\). Take \(V=-CX\)
at excess \(3j\). This cancels the discrepancy at \(2j\)
and changes the linear residue by \(c\). All subsequent
corrections to obtain ordinariness on \(J\) have excess
\(>3j\) by the perfect pairing. Additivity follows from
\(2J>2j\) and the ordinary law above \(2j\).
The increments stay at least \(j\) by the same translated
coefficient bounds. This proves \eqref{calc:227a}, with its residues
intrinsic by the last part of Proposition~\ref{calcs:D5.8}.

\proofstep{1}{A pairing on the self-twist digits}\hypertarget{proofstep:5176835}{} 

Over the algebraic closure of the residue field write
\begin{equation*}
\fitmath{.987\linewidth}{\mathcal L(X)=\rho(X^4+A X^2+B X)+(\rho A X)^{1/2}
                       +(\rho X)^{1/4},\qquad V=\ker\mathcal L .}
\end{equation*}
Its fourth power is \eqref{calc:226b}, so \(V\) has binary dimension
four. Set \(H=X^4Y+XY^4,\ K=X^2Y+XY^2\). On \(V\) use
\begin{equation}\label{calc:227b}
\fitmath{.86\linewidth}{[X,Y]=\rho(H+A K)+(\rho H)^{1/2}.}
\end{equation}
It is alternating and biadditive. Its sum with its square
root is \(Y\mathcal L(X)+X\mathcal L(Y)\), so it takes
values in \(\mathbf F_2\) on \(V\). For \(X\ne0\) its
square has degree eight in \(Y\) with leading coefficient
\(\rho^2 X^2\). It cannot vanish on \(V\). Thus \eqref{calc:227b}
is perfect.

There is an equivariant bijection
\begin{equation}\label{calc:227c}
\fitmath{.86\linewidth}{{\{(a,b): b\ne0,\ \eqref{calc:227a}\}
 \ \longleftrightarrow\
 \{\text{Lagrangian planes in }(V,[\, ,\,])\},\quad
 (a,b)\longmapsto\ker(X^4+\alpha X^2+\delta X).
 }}
\end{equation}
For the proof first note that the displayed plane is
exactly the solution space of
\(\rho b X+(\rho a X)^{1/2}+(\rho X)^{1/4}=0 .\)
This is also the condition that a ground character of
digit \(X\) at break \(j\) kill the norm on grade \(j\)
of the arithmetic field. Evaluate that norm on
\(1+t/\beta\) as in \eqref{calc:226b}. After unramified extension
making the field biquadratic by \eqref{calc:224b} in the tower case
or by \eqref{calc:140e} when the normal closure has tame quotient
unramified, it is the plane of the four permutation
characters, by their breaks and distinct leading digits.
In fact the normal closure here always has unramified
tame quotient. In the primitive-field case its tame
inertia acts faithfully on the wild four-group and
the unique lower jump is the tame index times the
integer \(j\), forcing this action to be trivial by the
uniformizer calculation of \eqref{calc:129a}.

For \(X\) on the plane, divide \(\mathcal L(X)\) by
\(\rho\) and use the last equation. The remainder is
\(aX^2+cX+(\alpha X/\rho)^{1/2}\), whose square is zero
since \(c^2=a^2\alpha\) and \(a^2\delta=\alpha/\rho\).
Also \(H=\alpha K\), and for independent \(X,Y\) on the
plane \(K=XY(X+Y)=\delta\). Hence \eqref{calc:227b} vanishes
by the same identity. Conversely the plane recovers
\(\alpha,\delta\) by its monic root polynomial, then
\(b\) by fourth rooting and \(a=A+\alpha\).
To check exhaustion, eliminate \(a\) using
\(a=A+(B+b+\delta)/(\rho b^2)\). The remaining equation is
\begin{equation}\label{calc:227d}
\fitmath{.86\linewidth}{b^{15}+B b^{14}+\rho^{-1} A^2 b^{12}
               +\rho^{-3}B^2 b^8+\rho^{-9}=0 .}
\end{equation}
All steps are reversible for \(b\ne0\). Its derivative is
\(b^{14}\), giving fifteen distinct nonzero choices.
The number of Lagrangian planes is
\(15\cdot6/(3\cdot2)=15\) by counting ordered bases.
All formulas commute with residue-field Galois action.
This proves \eqref{calc:227c}. In particular a rational inverse at
the leading coefficients is equivalent to a stable
Lagrangian plane. No splitting of the fifteen choices
over the ground residue field is assumed.
\end{proof}

\begin{lemma}[Lifting a rational plane through the higher coefficients]\label{calcs:D5.10}
Fix a rational Lagrangian plane as in \eqref{calc:227c}.
On the branch determined by this plane, the arithmetic polynomial
and ordinary character on \(U_D^{j+1}\) determine the compact
polynomial and the prescribed character on \(U_{D_*}^{j+1}\)
of \eqref{calc:228b}, and conversely. Both polynomials are taken
to excess \(4j\), allowing differences of excess exactly \(4j\).
On the compact side we take the polynomial before the final
change that makes the label ordinary.
\end{lemma}
\begin{proof}
Keep the setting of \eqref{calc:227a}, and put \(J=j+1,\ L=(j+1)/2\).
A rational Lagrangian plane in \eqref{calc:227c} fixes \(a,b\) in
the ground residue field, \(b\ne0\). The leading changes are
given by \eqref{calc:227a}. Consider the compact polynomial
before the change of label. Its quadratic and linear residues are
\(A\) and \(b+\delta\). Its prescribed law is
\begin{equation}\label{calc:228b}
\fitmath{.86\linewidth}{\Lambda(1+g(\gamma))=\psi_{D_*}(\gamma g(\gamma))
                           \psi_F(-C g_2),\qquad
                \partial g(\gamma)\ge J,\quad \deg g\le3 .}
\end{equation}
\proofstep{1}{The midpoint law}\hypertarget{proofstep:5181802}{} 

By \eqref{calc:225d} and \eqref{calc:145d} only the formal part \eqref{calc:145e} needs
checking below \(2j\). The proof for odd grades \(>j\)
is unchanged, using localization at \(J\) and
\(k'-j>0\). For \(k\equiv2\bmod4,\ k\ge J\) the same
proof works when \(k-1>j\). At \(k=j+1\) one must retain
the factor at the second odd increment in \eqref{calc:107q}.
We use \(y=t\beta^\epsilon,\ z'=t'\beta^\epsilon\) of grades
one and \(j\) on the same line, with \(B\) as in \eqref{calc:145g}.
In the formal sums, after conjugation on the upper line,
put \(P_t(x)=\psi_F(-t E(Bx))\). The sums at \(t,t+t'\)
localize on \(x_t+\pp_D^j\), those at zero and
\(t'\) on \(\pp_D^j\). Indeed \(P_{t'}\) kills
grade \(J\), and its polar is trivial between grades
\(L,j\), with margin \(-s+j+L+j+3j=L\). On grade \(j\)
itself \(P_t(v)=\psi_D(-BD_2r_t v)\) by \eqref{calc:144d}, since
\(j+(1-s)/2>-3j/2\) and \(1-s+2j+4j>0\). Consequently
\begin{equation*}
\fitmath{.987\linewidth}{\frac{(Q P_t)(x_t+v)}{(Q P_t)(x_t)}=Q(v),\qquad
 P_{t'}(x_t+v)=P_{t'}(x_t)P_{t'}(v) .}
\end{equation*}
In the quotient of the four sums the residual sum with
\(P_{t'}\) cancels against the factor at \(z'\).
This leaves just the evaluation at \(x_t\) used after
\eqref{calc:145g}, with the same sign convention. There the
denominator error has grade \(2k-1>2j\). This proves
\eqref{calc:145e} on all the required generators.
For clarity, the change of ordinary phase on this ideal is
\[
 \frac{\psi_{D_*}(\gamma g(\gamma))}
      {\psi_D(\beta g(\beta))}=\psi_F(C_4 g_2).
\]
Indeed the changes in the first three power sums are
\(0,-2C_2,3p_3 C_2+3C_4\), and the change in the fourth
has grade at least \(4e-16j\) by Newton's identities.
Since \(\partial g_i\ge is+J\), \(\partial p_3\ge-2j\)
and \(4e>2j\), only \(C_4g_2\) remains in the character.
It cancels the contribution of \(\mathcal R^{-1}\) in
\eqref{calc:225b} by \eqref{calc:225d}, proving \eqref{calc:228b}.

\proofstep{2}{Precision in a fixed branch}\hypertarget{proofstep:5183262}{} 

We use \eqref{calc:146a} with \(u=j,\ 3j<W\le4j\). In the branch
\(a,b\) the arithmetic polynomials are equidistant
since the derivative has exact excess \(3j\).
Equations \eqref{calc:146b}--\eqref{calc:146d} apply with \(r=j\) and
\(d=(W-3j)/2\). In particular the two changes in the
displacements have excess at least
\begin{equation}\label{calc:228c}
\fitmath{.86\linewidth}{2W-4j>W-j,\qquad 2W-3j>W .}
\end{equation}
For a target compact polynomial with the prescribed
residues, take the constant and cubic coefficients unchanged
and start with any quadratic and linear lifts of \(a,b\).
Iterate the inverse in \eqref{calc:146d}. Successive inputs initially
agree in \eqref{calc:146a} for \(W=3j+1\) by \eqref{calc:225e}. They improve
by at least one until \(W=4j\), when even the first
displacement difference has full excess \(4j\).
Thus one solves to full excess \(4j\), independently of
the dual representatives. Two outputs agreeing to full
excess \(W>3j\) have inputs satisfying \eqref{calc:146a} there by
the same improvement. At \(4j\) full input agreement
follows, and full input agreement there also gives full
output agreement.

There is an additional strict gain needed for the law.
For outputs agreeing to full excess \(W\), \eqref{calc:228c}
implies \([\Delta p_2]>W-j\) on the inputs. Thus
\(\partial\Delta E(x)>2v+W-j\) for \(\partial x=v\)
by the multiplication matrix proof of \eqref{calc:146b}.
When \(d\) is integral test the first duality of \eqref{calc:144b}
also at \(v=-j-d\). The change in the second minor is
now of positive grade and the trace error is of grade
at least \(v-2j+W=d>0\). This grade belongs to the
duality domain since \(j\) is odd and \(d\le j/2\).
It follows that
\begin{equation}\label{calc:228d}
\fitmath{.86\linewidth}{\partial\Delta D_2>-2j+d,\qquad
              \partial\Delta C+2s>-2j+2d .}
\end{equation}
For nonintegral \(d\) the first strictness is automatic.
The second follows by the polar and pure bounds of \eqref{calc:144b}
and the strict minor estimate just obtained, applied to
\(D_2\beta\) with the product errors of \eqref{calc:146b}.
Indeed the matrix error term gains \(W-j=2j+2d\)
strictly, and the polar gain \(3j+d\) exceeds \(2j+2d\).
Thus the prescribed discrepancies \(\psi_F(-Cg_2)\) agree on corresponding increments
of grade \(v\ge J,\ v+W\ge s\), since
\(v-2j+2d=v+W-s\). This is the strictness lost by direct
substitution in the last inequality of \eqref{calc:146d}.

\proofstep{3}{Realizing the prescription on one compact class}\hypertarget{proofstep:5185748}{} 

Begin with an ordinary presentation above \(j\) in Proposition~\ref{calcs:D5.8}.
Change its linear coefficient at excess \(3j\) by
the inverse of the change in \eqref{calc:227a}, using the last-column
pairing of \eqref{calc:227a}. The result has residues \(A,b+\delta\),
and its discrepancy agrees with \eqref{calc:228b} at grade \(2j\)
by \eqref{calc:225c}. For each \(3j<W<4j\) apply the same pairing
at grade \(s-W\), with a displacement of excess \(W\).
The prescribed discrepancy at this grade is independent
of the new choice by \eqref{calc:228d}. Thus one can improve the
agreement by one grade until \(J\). All changes preserve
the bound \(j\) on the increments since their excess
is at least \(3j\). The ordinary law above \(2j\)
and \(2J>2j\) justify the additive pairings throughout.

Conversely two prescribed presentations of the same class
and branch agree to full excess \(3j\) by ordinary
comparison above \(2j\) in \eqref{calc:140h}, with shift
\((s+1)/2-2j-1\). At \(2j\) the prescribed discrepancies
agree by \eqref{calc:225e}, forcing excess \(3j+1\). From there
\eqref{calc:228d} and the pairing force excess \(4j\), exactly as
after \eqref{calc:146e}. Transport at excess \(4j\) preserves the
prescription, since the pairing vanishes on \(J\).
This proves the claimed precision. No strict root-separation assertion
at excess \(4j\) was used.
\end{proof}

\begin{proposition}[The inverse with a specified Lagrangian plane]\label{calcs:D5.11}
Suppose \(s=5j\) is odd and \(8e<s<10e\). There is a bijection
between the \(F\)-isomorphism classes of pairs \((D/F,\theta)\),
where \(D/F\) is equidistant of increment \(j\) and
\(\Sw_D\theta=2j\), and the compact classes of
Proposition~\ref{calcs:D5.8} equipped with a Lagrangian plane
of \eqref{calc:227b} stable under residue Frobenius. Frobenius
need not fix the plane pointwise.
The bijection identifies determinants with central characters
and preserves the signed local factors for characters and for
tests induced from the unramified quadratic extension.
\end{proposition}
\begin{proof}
\proofstep{1}{Field ambiguity modulo the additive polynomial}\hypertarget{proofstep:5188666}{} 

Fix the arithmetic inverse polynomial of Lemma~\ref{calcs:D5.10} to
excess \(4j\). Only its constant term can vary at
exact excess \(4j\), by the four distinct valuation
classes. Write the change as \(z^4 K\) with residue
\(\bar K\in\mathbf k\). Put
\(R(U)=U^4+aU^2+bU .\)
Changing \(\beta\) by \(zU\) with \(U\) integral gives
precisely \(R(\bar U)\) at this grade, by expansion of
\(P(\beta+zU)\) and the coefficient bounds. Thus the
possibilities modulo changes of ordinary coefficient
and field identification are parametrized by
\begin{equation}\label{calc:229b}
\fitmath{.86\linewidth}{\mathbf k/R(\mathbf k).}
\end{equation}
Indeed the ordinary coefficients of one label differ by
relative grade at least \(j\) by the raw trace conductor,
and the digit of any difference at equality can be taken
from the ground field. Once the constant difference has
been removed at this grade, evaluation has excess \(>4j\).
A unique root is closer than relative grade \(j\), by
the three equal distances, and Krasner identifies the fields.
In the same way
\begin{equation*}
\fitmath{.86\linewidth}{|\operatorname{Aut}_F D|=|\ker R(\mathbf k)|.}
\end{equation*}
Each root digit of \(R\) gives an approximation of excess
\(>4j\), hence an actual conjugate in \(D\). Distinct
conjugates have distinct digits. These arguments use that
\(\beta\) has odd grade, so its increments agree with
those of a uniformizer.

On the compact side the corresponding displacement of
\(P_*\) at excess \(4j\) is just the same constant change.
Indeed \eqref{calc:228c} gives excess at least \(4j\) for the other
changes, and the quadratic and linear terms cannot attain
that grade. Transport a fixed compact type to the different
outputs \(P_*\). On the grade-\(j\) units \(1+t/\gamma\),
\(t=zT,\ T\) integral, the transported label changes by
\begin{equation}\label{calc:229d}
\fitmath{.86\linewidth}{(-1)^{\Tr_{\mathbf k/\mathbf F_2}
                              (\rho\bar K\bar T)} .}
\end{equation}
To check this, use \eqref{calc:116d} in the power basis as in \eqref{calc:227a}.
The coefficient of \(\gamma^3\) in \(t/\gamma\) is
\(-t/\nu\); the changed column is \(-z^4 K\) to leading
order. The error grades are positive even at \(v=j\)
since \(-s+4j+2j>0\). The two ordinary phases here both
evaluate at the ground trace \(4t\), of positive valuation.
Using the inverse generator in place of the power
coordinates changes the increment by grade at least \(5j\),
where the labels are trivial. This gives \eqref{calc:229d}.

\proofstep{2}{The quadratic refinement on the middle grade}\hypertarget{proofstep:5191238}{} 

Let \(Q_{\rm m}(T)=Q(t/\beta)\) for \(t=zT\), viewed on
\(\mathbf k\). The refinement \(Q\) is that of \eqref{calc:144e}.
It is trivial on grade \(j+1\), and its polar here is
\begin{equation*}
\fitmath{.987\linewidth}{(-1)^{\Tr_{\mathbf k/\mathbf F_2}
                                (\rho b\,\bar T\bar S)}}
\end{equation*}
by \(\Tr(1/\beta)=-p_1/\nu\).
As the label varies with its fixed ordinary restriction,
one obtains every refinement of this polar, each determined
by the label on \(U_D^j\). This follows by extension of
characters from the unit subgroup. The cubic at grade \(j\)
is trivial, as is \(\psi_D(t)\).

For this lower endpoint put, on the residue field,
\begin{equation*}
\fitmath{.987\linewidth}{U(T)=d n^{1/2}T^{1/2},\qquad V(T)=k n^{3/4}T^{1/4},
 \qquad \mathcal D(T)=T+U(T)+V(T).}
\end{equation*}
Here \(d,k\) are the digits of \eqref{calc:225e}, and \(\mathcal D(T)\)
denotes a residue map only. The grade-\(j\) digits
of \(a_t,b'_t\) of \eqref{calc:144f}, in the coordinate \(z/\beta\),
are \(U(T),V(T)\), respectively, by \eqref{calc:144c}.
The forward label satisfies
\begin{equation}\label{calc:229e}
\fitmath{.86\linewidth}{\Lambda(1+t/\gamma)
       =\frac{Q_{\rm m}(U(T))}
               {Q_{\rm m}(T)Q_{\rm m}(V(T))},\qquad
            \mathcal D(T)^4=T^4+\alpha T^2+\delta T .}
\end{equation}
Indeed in \eqref{calc:118c} the perturbation kills \(J\), hence the
sum localizes on grade \(j\). There it is precisely
\(\psi_D(-D_2 r_t x)\) by \eqref{calc:144d}. Translation in the
perfect middle-grade pairing gives \(Q_{\rm m}(U(T))^{-1}\).
In \eqref{calc:144i} the cubic vanishes and the \(E(b'_t)\) phase
cancels the \(D_2 r_t b'_t\) phase by the same duality.
The remaining value is \(Q_{\rm m}(V(T))\). This proves
\eqref{calc:229e}, including \(T=0\). In particular this calculation
does not depend on the choice of constant term at excess
\(4j\), provided the same refinement is chosen.

For a fixed refinement, the ratio between the desired
compact label and \eqref{calc:229e} is a character of the additive
grade \(j\), by \eqref{calc:228b}. Changing the refinement by a
linear character \(\ell\) multiplies the answer by
\(\ell\circ\mathcal D\). These changes give exactly the annihilator
of \(\ker\mathcal D\) and have kernel of cardinality \(|\ker\mathcal D|\)
on the character group. Now
\begin{equation}\label{calc:229f}
\fitmath{.86\linewidth}{\ker\mathcal D=\ker(T^4+\alpha T^2+\delta T)(\mathbf k)
                = R(\mathbf k)^\perp}
\end{equation}
for the trace pairing with coefficient \(\rho\), by the
adjoint equation in \eqref{calc:227c}. Thus \eqref{calc:229d} supplies exactly
the missing values on \(\ker\mathcal D\), with a unique choice
in \eqref{calc:229b}. The remaining freedom of refinement has size
\(|\ker\mathcal D|=|\ker R(\mathbf k)|\). This is precisely the
conjugation freedom. In fact every nonidentity automorphism
has break \(j\), so \eqref{calc:129b} distinguishes its conjugate
label already on grade \(j\). Conjugation leaves the
induced representation unchanged. With an ordinary
coefficient fixed in \(D\), the conjugated label is still
ordinary there on grade \(j+1\), since the conjugate
coefficient differs relatively by grade \(j\). Its output
at the same \(\gamma\) therefore agrees by Proposition~\ref{calcs:D5.6} and
compact separation at a common coefficient. This proves
the assertion about conjugation without choosing the
individual roots of the plane over \(\mathbf k\).

\proofstep{3}{Lower unit grades and independence of corrections}\hypertarget{proofstep:5194775}{} 

Hold the successful choice on grade \(j\) fixed. If
\(\theta'/\theta\) kills \(U_D^{R_0+1}\) with
\(L\le R_0<j\), the ratio of the two corrections kills
\(U_D^{R_0}\) by \eqref{calc:145i}--\eqref{calc:145l}. Here we mean the
corrections on units as proved in Proposition~\ref{calcs:D5.6}, with the
prescribed value \(r_0(\beta)\) at the generator.
Explicitly the first bound at odd \(k\ge R_0\) is
\(j-2R_0+k\ge j-R_0>0\), and the second is at least
\(3(j-R_0)/4\). At a missing grade \(N\ge R_0\),
\(k=N-1\), the bound in \eqref{calc:145l} is
\(j-2R_0+N\ge j-R_0\). The two numerator margins after
\eqref{calc:145l} remain at least \((j+1)/4\) and \(1/4\),
respectively, and the denominator margins are positive
since \(j>1\). If the ratio kills grade \(L\), the
refinements and all corrections already agree, including
the generator value. Thus one can successively correct
the label on every grade below \(j\), uniquely at each
step. Once the principal units agree, the remaining ratio
to the target factors through \(D_*^\times/U_{D_*}^1\).
This quotient is generated by the image of \(F^\times\)
and \(\gamma\), since the residue fields agree and
\(\gcd(4,5j)=1\). Modulo principal units the sole extra
relation is \(\gamma^4=-\nu\), from the common constant
coefficient. The same holds for \(\beta\) on the arithmetic
side. Thus fixing \(F^\times\) and sending \(\beta\) to
\(\gamma\) identifies the quotients. Pulling back the
remaining ratio adjusts \(\theta\) uniquely by
\eqref{calc:225b}, without changing any correction.

For independence, changing the arithmetic ordinary
coefficient within its allowed grade gives agreement of
the arithmetic polynomials to excess \(4j\), by the four
root distances. The outputs then agree to that excess
by \eqref{calc:228c}. Transport to the same output coefficient
and use Proposition~\ref{calcs:D5.6} and compact separation as after \eqref{calc:146e}.
This also treats changes of the dual representatives.
Conversely Lemma~\ref{calcs:D5.10} and \eqref{calc:229b}--\eqref{calc:229f} identify any two
preimages of the same compact class and plane up to
field identification and conjugation. Once their
coefficients and refinements have been identified,
the lower-grade uniqueness just proved identifies
their characters. This proves the bijection.
\end{proof}

\subsection{Scalar detection and independence of the plane}

\begin{lemma}[Scalar detection after one odd tame dilation]\label{calcs:D5.12}
Let two compact outputs of odd Swan \(s\) have
the same centre and scalar factors over \(F\). Suppose
that, over \(K=F(\varpi_F^{1/m})\) for an odd prime
\(m>21\) prime to the residue characteristic, their
embedded polynomials admit actual presentations with equal
scalar factors for every scalar of \(K\). Then the two
ground outputs are equal. Their ground polynomials agree
to excess at least \((s+1)/2\), after which ordinary
companion transport and scalar separation identify the
classes. The auxiliary compact labels need not be norm lifts.
\end{lemma}
\begin{proof}
\proofstep{1}{Scalar detection after odd tame extension}\hypertarget{proofstep:5197624}{}  The following proof works for arbitrary odd Swan quartic coefficients. At this step it suffices to produce scalar matches over the auxiliary field at the embedded polynomials. There is no requirement that the auxiliary compact labels be norm lifts.

We use conductor ideal \(\pp_K\). Put \(s'=ms,\ h=\lfloor s'/4\rfloor,\ d=s'-4h,\ H=\lfloor h/2\rfloor\). Choose a scalar with ordinary coefficient \(t\) of height \(h\), and vary by all characters of height \(\le H\). They are trivial on the scalar ordinary group and on the determinants of the compact matrix midpoint since \(4H<(s'+1)/2\). The lower scalar formula therefore determines \(P(-t)\) modulo \(U_K^{H+1}\), where \(P\) is the monic quartic. This determines the difference of the two evaluations to excess \(4(H+1)>(s'-d)/2\).

If a nonzero coefficient difference at degree \(i\), \(0\le i\le3\), has ground excess \(E_i=4v_F(\Delta p_i)+(4-i)s\), the corresponding term has excess \(mE_i+id\). These four numbers are distinct modulo \(m\). Thus there is no cancellation, and every \(mE_i>s'/2-(i+1/2)d\ge s'/2-21/2\). Since \(s\) is odd, \(E_i\ge(s+1)/2\). Ordinary companion transport and the ground scalar separation at a common coefficient give equality of the ground outputs. This argument is local and works in both characteristics for the stated compact formulas, with \(m\) prime to the residue characteristic.

For Corollary~\ref{calcs:D5.13} use exactly the two restrictions and the embedded dual representatives in its construction at the embedded polynomials. For lower scalar compatibility in Proposition~\ref{calcs:D5.14}, and also \eqref{calc:146g} in the strict equal-increment range, take one pair and its scalar translate. The translated line still has the same conductor by induction and the unchanged slope. Choose any ordinary coefficient for it. In both pairs an ordinary coefficient embeds as such. Indeed for \(H_0=(s-3u)/2\) the higher norm terms on grade \(mH_0+1\) have ground grade \(>2H_0\), and the trace reaches \(H_0+1\). The dual representatives embed by the prime-to-four calculation of \eqref{calc:189c}. Thus each displaced polynomial embeds. For the translate of the original compact output use the embedded shifted polynomial \(P_*(X-t_0)\), where \(t_0\) is the ground scalar coefficient, zero at height zero. The pullback of the scalar has that same coefficient on its ordinary group by the identical norm estimate with threshold half its height. The determinant expansion is valid since twice that height is below the matrix midpoint. These two auxiliary presentations have equal scalar factors by arithmetic twisting of the tests. The detection argument proves scalar compatibility directly, without the estimates in \eqref{calc:146f}--\eqref{calc:146g} or an assumption of base change for compact classes. In \eqref{calc:146a} use the extension of range just before \eqref{calc:144a} if dilation crosses \(6u+1\).
\end{proof}

\begin{corollary}[Independence of the Lagrangian plane]\label{calcs:D5.13}
Two arithmetic pairs in Proposition~\ref{calcs:D5.11} that induce
the same Weil class give the same compact class after
the Lagrangian plane is forgotten.
\end{corollary}
\begin{proof}
We apply Lemma~\ref{calcs:D5.12}.
Take the two arithmetic coefficients and the two actual
output polynomials \(P_*\) of Proposition~\ref{calcs:D5.6}. For an odd prime
\(m>21\) work also over \(K=F(\varpi_F^{1/m})\).
All hypotheses of Proposition~\ref{calcs:D5.6} persist with \(s'=ms,\ j'=mj\).
The restrictions are the respective inductions with norm
labels. Indeed the quartic and tame extensions are disjoint
by wild transitivity, and the labels are ordinary above
\(j'\) at the embedded coefficients. In the tame norm
the linear increment reaches grade \(>j\), and higher
terms have grade \(>2j\) in the original units.
The same dual representatives are available by \eqref{calc:189c}:
on the summand of exponent \(0<a<m\) the two traces
of the powers \(a,ia\) vanish for \(i=2,4\) since \(m\)
is odd. On the ground summand both phases are raised
to the \(m\)-th power. Thus one uses the original two
output polynomials over \(K\) exactly. No correspondence
for tame restriction of an arbitrary compact class is
being invoked.

The ground outputs have the same centre and signed scalar
factors by Proposition~\ref{calcs:D5.6}, as do these actual auxiliary presentations.
They therefore satisfy the scalar-detection hypotheses of
Lemma~\ref{calcs:D5.12}. It gives full ground coefficient excess
at least \((s+1)/2\); ordinary companion transport and
fixed-coefficient separation identify the ground classes.
No descent of a root number is needed.
\end{proof}

\begin{proposition}[Forgetting the plane in both directions]\label{calcs:D5.14}
Let \(s=5j\) be odd with \(8e<s<10e\). The correspondence of
Proposition~\ref{calcs:D5.11} induces a bijection between the
Weil classes described in Proposition~\ref{calcs:D5.5} whose
projective wild image admits a Frobenius-stable Lagrangian
plane and the compact classes of Proposition~\ref{calcs:D5.8}
whose coefficient space admits such a plane.
It identifies determinants with central characters and preserves
the signed local factors for characters and for tests induced
from the unramified quadratic extension. It commutes with
scalar twists preserving the minimum and extends to the full
scalar orbits with the same identities.
\end{proposition}
\begin{proof}
\proofstep{1}{The planes on the arithmetic side}\hypertarget{proofstep:5204183}{} 

Write \(G=\overline Y(P_F)\) with its perfect scalar
commutator pairing. In Proposition~\ref{calcs:D5.5} at integral \(j\), tame
inertia acts trivially on \(G\). Indeed pass to the
finite projective quotient (the centralizer of \(G\)
is \(G\) by the argument of \eqref{calc:129a}). If the tame index
is \(t\), the lower jump is \(tj\). The tame action
on that grade is by the \(tj\)-th power of the tame
uniformizer character and hence trivial. The centralizer
argument gives \(\overline Y(I_F)=G\).
After finite unramified extension the entire projective
image equals \(G\).

The arithmetic pairs inducing \(Y\) in Proposition~\ref{calcs:D5.11} correspond
bijectively to Frobenius-stable Lagrangians of \(G\).
For a stable plane \(L\) diagonalize its commuting
lifts. Their joint weights are four lines permuted
transitively by \(G/L\), by the perfect pairing.
The Weil group permutes the lines, so the stabilizer
and one character give the inducing pair. Its quartic
field has increments \(j\) by restriction to the
unramified extension where the permutation group is
\(G/L\), and the line has Swan \(2j\) by induction.
Conversely an inducing pair gives a system of four
lines permuted transitively already by wild inertia.
Since \(G\) is abelian its stabilizer is the common
kernel of this permutation action, a plane. Its lifts
commute on each line, so it is isotropic. The original
lines are its weight spaces. This construction is
independent of the chosen isomorphism to \(Y\) by
Schur's lemma. Every pair in Proposition~\ref{calcs:D5.11} indeed induces a
representation of Proposition~\ref{calcs:D5.5}. The induction is irreducible
by the single slope \(5j/4\) and Swan integrality.
After unramified extension the field is biquadratic
by \eqref{calc:227a}, so the proof from \eqref{calc:224c} applies directly.

\proofstep{2}{Equality of the geometric plane sets}\hypertarget{proofstep:5206004}{} 

Suppose first that \(Y\) has one rational plane, giving
the compact class \(\Pi\) by Proposition~\ref{calcs:D5.11} and Corollary~\ref{calcs:D5.13}.
Pass to a finite unramified extension \(K\) large enough
to trivialize the projective Frobenius action and split
\eqref{calc:226b}. The fifteen planes of \(G\) now give fifteen
distinct pairs for \(Y|_{W_K}\). By Corollary~\ref{calcs:D5.13} all fifteen
give the same compact class over \(K\). Its leading
\(n,A,B\) are exactly the embedded residues of \(\Pi\).
Indeed use the original pair with norm label and
embedded ordinary coefficient. The residue character
has the same \(\lambda\) by trace transitivity, and
\eqref{calc:227a} proves the assertion, without assuming any
base change of compact classes.

By Proposition~\ref{calcs:D5.11} the fifteen pairs give distinct planes of
\eqref{calc:227b} over \(K\), hence all of them. In fact the
identification is canonical on the geometric digits.
The characters of the projective group \(G\) give a
four-dimensional binary space of quadratic characters
of \(K\) with every nonzero member of break \(j\).
Its leading-digit map is injective. For a plane \(L\)
the annihilator of \(L\) in this character space is
precisely the four permutation characters. Their digits
form the plane in \eqref{calc:227c}. Every vector of either space
belongs to a Lagrangian, so the two leading-digit spaces
agree. The pairings agree as well. On the dual of \(G\)
use the form transported by its commutator pairing.
Two independent digits pair to zero exactly when they
span one of the identified planes, which determines
the binary form. All identifications commute with
Frobenius, using the ground uniformizer in the digit map.

It follows that all rational planes of \(\Pi\) come
from rational planes of the original \(Y\). For each
one the inducing pair over \(F\) maps to that compact
class by Corollary~\ref{calcs:D5.13} and to the specified plane by \eqref{calc:227c}.
Now if another \(Y'\) gave \(\Pi\), take the plane of
one of its pairs. The same marked compact class is
already obtained from \(Y\). Uniqueness in Proposition~\ref{calcs:D5.11}
gives isomorphic pairs, hence \(Y'=Y\) up to isomorphism.
Surjectivity is immediate from Proposition~\ref{calcs:D5.11}. This proves
Proposition~\ref{calcs:D5.14} including both directions of independence.

\proofstep{3}{Compatibility with scalar twists}\hypertarget{proofstep:5208304}{} 

We use the second application of Lemma~\ref{calcs:D5.12} to an inducing
pair and its translate by any scalar character of height
\(h<s/4\). The line keeps its conductor by induction and
the unchanged slope. That calculation supplies actual auxiliary
presentations at the embedded output polynomial of the translated
pair and at the embedded shifted polynomial \(P_*(X-t_0)\) of
the original output, where \(t_0\) is the scalar coefficient
and is zero at height zero. The centres and signed scalar
factors agree by Proposition~\ref{calcs:D5.6} and arithmetic twisting of
the tests. Scalar detection therefore identifies the ground
outputs. This includes tame and unramified characters with
zero shift. The nonintegral slope then extends the assertion
to the full scalar orbits as after \eqref{calc:146g}.
\end{proof}

\subsection{Unramified transport and descent}

\begin{lemma}[Unramified transport of the compact output]\label{calcs:D5.15}
Suppose \(s=5j\) is odd and \(8e<s<10e\).
An unramified extension \(K/F\) of degree \(m\) carries
a genuine compact presentation at \(\gamma\) as in
Proposition~\ref{calcs:D5.8} or Proposition~\ref{calcs:D5.6} to
\[
 \gamma_K=\gamma,\qquad
 \Lambda_K(x)=(-1)^{(m-1)v_{D_*K}x}
                 \Lambda(N_{D_*K/D_*}x).
\]
This operation preserves the ordinary matrix midpoint,
commutes with ordinary companion transport, and preserves
the law above grade \(j\) when that law is available.
For the matched pairs of Proposition~\ref{calcs:D5.14}
it identifies the arithmetic and compact geometric self-twist
groups equivariantly under residue Frobenius, including their
signs.
\end{lemma}
\begin{proof}
First define the compact operation without choosing a plane.
For \(K/F\) unramified of degree \(m\) and any genuine presentation
at \(\gamma\) of Proposition~\ref{calcs:D5.8} or Proposition~\ref{calcs:D5.6}, put
\begin{equation}\label{calc:232a}
\fitmath{.86\linewidth}{\gamma_K=\gamma,\qquad
    \Lambda_K(x)=(-1)^{(m-1)v_{D_*K}x}\Lambda(N_{D_*K/D_*}x).}
\end{equation}
The ordinary matrix midpoint persists by the trace and the
higher norm bounds. If the label is ordinary above \(j\), that
law also persists since \(2(j+1)>s-w\).

This operation commutes with ordinary companion transport,
also for presentations not ordinary at the earlier grade.
To check it, put two isomorphic presentations on the same
chain in their power bases by the shift-zero argument of
Lemma~\ref{calcs:D1.65}. For \(n=(s+1)/2\) the normalized
uniformizer matrices differ in grade at least \(n+1\).
Scaling, or inverting and scaling, gives the corresponding
coefficient matrices equal to relative grade \(n\). Thus
the polynomials agree to excess at least \(n\), with no
nearest-root separation hypothesis.
Their extended characters agree there by fixed-coefficient
separation. For corresponding elements with multiplication
matrices \(X,X'\) over \(K\), the relative change has chain
order \(\ge n\). Denote the conjugate pairs by \(X_i,X'_i\)
and the corresponding products by \(Z,Z'\), the two ground
norm matrices. Let \(G\) be multiplication by \(\gamma\)
in the first field. Then
\begin{equation*}
\fitmath{.987\linewidth}{\tr\big(G(Z'Z^{-1}-1)\big)\equiv
 \sum_i\tr\big(G(X'_i X_i^{-1}-1)\big)
                                         \pmod{\pp_K}.}
\end{equation*}
Terms with two changes vanish since \(2n>s\), and each
linear term follows by cyclicity since \(G\) commutes with
the \(X_i\). The right side is the trace down to \(F\) of
the single matrix expression. The valuation signs agree.
This is the required equality on the second field after
extension, and the ordinary matrix characters already coincide.
Thus \eqref{calc:232a} is independent of the presentation.
It is transitive by norm transitivity, since a further
unramified degree \(f\) gives sign
\((-1)^{((f-1)+f(m-1))v(x)}=(-1)^{(fm-1)v(x)}\)
with \(v\) normalized on the final compact field.

Now suppose a plane is stable. For a pair of
Proposition~\ref{calcs:D5.11} its arithmetic restriction is induction
of the norm label at the same \(\beta\). The norm
preserves its ordinary law above \(j\) by the same argument.
The two dual representatives giving \(P_*\) in Proposition~\ref{calcs:D5.6} also
work over every unramified extension. We use an integral residue
basis and the proof of \eqref{calc:189c}, since the differences between
the traces of the second and fourth powers and the powers
of the traces are divisible by two. Thus the compact
output over \(K\) can be taken at the same \(\gamma\).
It equals \eqref{calc:232a}. For degree two this is Proposition~\ref{calcs:D5.6}, including
the sign. It remains to check odd \(m\), by transitivity.

The output label over \(K\) is Galois invariant, by the
invariant coefficient, covariance of its centre and scalar
tests, and fixed-coefficient separation. On embedded elements
of \(D_*^\times\) its values are exactly the \(m\)-th powers
of the ground values. Indeed the signed arithmetic factors
for every scalar and its pullback obey this power rule by
unramified induction. The product of the unramified twists
of order dividing \(m\) is one, and the permutation
induction constant is one since the nontrivial characters
pair with their inverses. We use the same ordinary scalar
coefficient, valid by norm pullback. The lower and upper
compact endpoints therefore give the power rule at
\(\gamma+t\), with the scalar reference also raised to the
\(m\)-th power. Ground factors use determinants, so \eqref{calc:107q}
and the valuation generator give the assertion. On all
principal units, invariance now gives
\(\Lambda_K(x)^m=\Lambda_K(Nx)=\Lambda(Nx)^m .\)
The values have two-power order, so the desired equality
holds there. All residue units are supplied by \(K^\times\)
and use the determinant. The embedded generator together
with \(K^\times\) supplies every valuation. This proves
\eqref{calc:232a} for the scalar comparison in all degrees.

\proofstep{1}{Equality of arithmetic and compact self-twists}\hypertarget{proofstep:5213599}{} 

Work now over an unramified field where \(D\) is biquadratic
and the construction of \eqref{calc:224c} gives the sixteen arithmetic
self-twists. Such an extension suffices by the unramified
normal-closure argument of \eqref{calc:227c} and the last part of Proposition~\ref{calcs:D5.5}.
A nonidentity arithmetic self-twist \(\kappa\) has break
\(j\). For every scalar \(\chi\), Proposition~\ref{calcs:D5.6} gives
\(w(\Pi\kappa\chi)=w(Y\kappa\chi)=w(Y\chi)=w(\Pi\chi).\)
Here use the corresponding lifted pair, with the field
name suppressed. This already forces \(\kappa\) to fix
the compact class. Indeed its compact coefficient
changes from \(\gamma\) to \(\gamma+a_\kappa\), where
\(v_Fa_\kappa=-j\), by the determinant calculation of Proposition~\ref{calcs:D5.8}.
All four normalized root distances have relative grade
at least \(j\), giving excess \(4j\ge n\). Ordinary
transport puts the two types at one coefficient. Their
centres agree by \(\kappa^4=1\), so compact separation
applies. This uses neither an arbitrary identification of
ordinary digits nor an assumption of a converse theorem for
scalar tests at different coefficients.

There are at most sixteen compact self-twists by Proposition~\ref{calcs:D5.8},
with precisely one lift of each possible leading digit.
Thus the two groups coincide, including all signs.
The equality persists under further unramified extension.
In particular it identifies the geometric unit characters
and is equivariant under residue Frobenius.
\end{proof}

\begin{proposition}[Odd unramified descent without a stable plane]\label{calcs:D5.16}
Suppose \(s=5j\) is odd and \(8e<s<10e\). The bijection of
Proposition~\ref{calcs:D5.14} extends to the entire stratum of
minimum Swan conductor \(s\), with no hypothesis on stable
planes. The determinant and local factor identities of that
proposition hold for all scalar twists.
On the complement of \eqref{calc:223a} the bijection commutes
with arbitrary unramified restriction via \eqref{calc:232a}
and is equivariant under isomorphisms of ground data with
trace-compatible additive characters.
\end{proposition}
\begin{proof}
First, the compact operation \eqref{calc:232a} is faithful modulo the
unramified twists killed by restriction. Also every invariant
class over a cyclic unramified extension \(K/F\) of odd
degree \(m\) in this sector descends. Choose an ordinary
presentation above \(j\). Its conjugate polynomials agree
to excess \(4j\) by the pairing of \eqref{calc:140h}, as at the end
of Proposition~\ref{calcs:D5.8}. Average coefficients to get a ground polynomial
at that precision. Its root has the required odd grade,
and its increments are at least \(j\) by the translated
polynomial bounds of Proposition~\ref{calcs:D5.6}. Ordinary transport applies and
the earlier ordinary law survives by \eqref{calc:116d}--\eqref{calc:116e} on
grade \(j+1\). Invariance identifies the transported
label with its conjugates by separation at a fixed coefficient.
By Hilbert 90 the label factors through the norm, since
the extension of compact fields is unramified cyclic.
Extend it over the ground valuation generator. Its ordinary
law on \(U^{j+1}\) follows by surjectivity of the norm on
that group and the higher-term estimate in \eqref{calc:232a}. Conversely
if two ground classes have the same lift, their polynomials
agree to excess \(4j\) by \eqref{calc:140h} over \(K\). Transport
them to one coefficient over \(F\), commuting with \eqref{calc:232a}.
Now the two labels agree on all units by norm surjectivity,
and differ by an unramified character of order dividing
\(m\). This proves the claims.

On the Weil side every invariant class over \(K\) extends
by cyclic Clifford theory, uniquely modulo the same unramified
twists. The wild group and Swan are unchanged. All statements
are compatible with the central character and determinant by
norm pullback. For an invariant pair of matched classes the
two ground descents can therefore be matched uniquely after
one is fixed. Indeed the possible determinant discrepancy is
an unramified character of order dividing \(m\), and taking
fourth powers is an automorphism on that group.

Choose an odd Frobenius orbit among the fifteen geometric
planes on the given side alone. On the compact side these are
the planes of Proposition~\ref{calcs:D5.9}, whose defining residues
are preserved by \eqref{calc:232a} by Proposition~\ref{calcs:D5.8}.
Take \(K/F\) of that odd unramified degree and match over \(K\)
by Proposition~\ref{calcs:D5.14}. Conjugating the inducing data and
their signed label gives a match for the conjugate input,
since the trace character is invariant. The input class is
invariant, so uniqueness in Proposition~\ref{calcs:D5.14} gives
invariance of the output class even if the plane moves.
The preceding descent now gives the respective inverse over \(F\). Enlargement to an odd unramified multiple
preserves the comparison by \eqref{calc:232a} applied to the inducing pair,
so the result is independent of the odd degree chosen.
Lower twists stay in the complement by scalar invariance
of \eqref{calc:223a} and Proposition~\ref{calcs:D5.5}. The compact lift commutes with
them by the matrix determinant calculation at the shifted
coefficient and norm transitivity. Thus Proposition~\ref{calcs:D5.14} over the
extension and uniqueness with determinant give scalar
compatibility over the ground field.

\proofstep{1}{The signs in odd unramified descent}\hypertarget{proofstep:5218752}{} 

Fix any scalar \(\chi\). The two signed roots at \(\chi\)
have equal \(m\)-th powers by unramified induction for the
arithmetic factor and the compact endpoints with \eqref{calc:232a}.
For the latter, both trace and norm at an embedded argument
give the power rule, also for the fourth power of the
upper scalar reference. To descend absolutely one can first
make the common determinant of the twisted pair of two-power
order by a further tame and unramified twist. The following
checks justify both this normalization and removal of the
odd power.

\noindent\(\bullet\)\enspace The variation by a character trivial on principal units
  already agrees. On the compact side the point, in the
  inverse-character convention, is \(N(\gamma+t)\)
  modulo principal units, where \(t\) is the ordinary
  coefficient of \(\chi\) or zero. In the upper order the
  Tate reference contributes \(t^4\) and the unit supplies
  the quotient by \(t^4\). The point embeds unchanged over
  \(K\). On the arithmetic side write \(Z\) for the twisted
  quartic and let \(\mu\) be a tame character of \(K^\times\).
  Induction in dimension zero gives
  \[
  \frac{w_K(Z_K\mu)}{w_K(Z_K)}
   =w_F\bigl(Z\otimes(\Ind_{W_K}^{W_F}\mu-\Ind_{W_K}^{W_F}1)\bigr)
   =\frac{w_F(Z\,\mu|_{F^\times})}{w_F(Z)}.
  \]
  Indeed the virtual difference is tame of dimension zero and
  has determinant \(\mu|_{F^\times}\) by transfer. The last
  equality follows from \cite[4.6]{DeligneHenniart}, since \(Z\)
  has positive slope. Thus the arithmetic point also embeds,
  for any tame extension with the trace additive character.
  The two points agree over \(K\) by Proposition~\ref{calcs:D5.14} and
  separation by tame characters, hence over \(F\) since
  \(F^\times\cap U_K^1=U_F^1\).

\noindent\(\bullet\)\enspace Put \(L=\mathbf Q(\mu_{2^\infty})\). With determinant
  of two-power order the fourth power of the arithmetic
  root belongs to \(L\). Indeed the representation has
  finite image after this normalization, since inertia has
  finite image, a Frobenius power centralizes it, and the
  wild restriction is irreducible. Every automorphism fixing
  \(L\) preserves this wild restriction by character values.
  Thus the conjugate representation differs by a character
  trivial on wild inertia, by the invariant intertwining
  line. Its fourth power is one by the determinant, so it
  is unramified of order dividing four. The root changes
  by a fourth root of unity. Here equivariance of the local
  constant follows from Brauer induction and the Tate sums
  with the chosen additive character and \(q^{1/2}\) fixed.

\noindent\(\bullet\)\enspace The normalized compact root lies in \(L\) as well. For
  a total scalar \(\chi'\) after normalization, the label
  \(\Lambda(\chi'\circ N)\) on the compact field has
  two-power values on units by its centre and total
  ramification, and also on the valuation generator by
  taking its fourth power. The lower endpoint suffices
  directly. Above, combine the denominator with the Tate
  reference at \(t\). The fourth power of the scalar
  value at \(t\) restores the full norm at \(\gamma+t\).
  The residual scalar sum uses only principal units,
  additive phases and powers of \(q^{1/2}\).

Consequently the fourth power of the discrepancy is an
odd root of unity in \(L\), hence one. Its \(m\)-th
power was one, so the signed roots agree. For the tests
from the unramified quadratic \(H/F\) use the same
descent over \(H\) with the odd extension \(KH/H\).
Indeed \eqref{calc:232a} commutes with the quadratic lift, and over
\(K\) the quadratic lift is matched by Proposition~\ref{calcs:D5.6}. Step~\hyperlink{proofstep:3204449}{(4)} of the proof of
Lemma~\ref{calcs:D1.1} now gives these tests over \(F\), since
the valuation sign is negative at the lower endpoint of order
\(-s\) and positive at the upper endpoint of order \(-4h\)
for a character of height \(h\).

Together with the classes in \eqref{calc:223a}, this accounts
for every class of minimum Swan conductor \(s=5j\).
On the complement
the comparison commutes with arbitrary unramified restriction
by \eqref{calc:232a}. Indeed for a further unramified extension apply
the odd descent argument with the same odd degree over
the new field. The two composites agree by \eqref{calc:232a} over
any common unramified multiple of the original splitting
degree. More precisely, one may take the tower of degree
\(m\) over the new field, containing the original degree
\(m\) extension. Uniqueness with determinant along that
odd step gives the assertion. This argument also proves
equivariance under isomorphisms of the ground data with
the trace-compatible additive characters.
\end{proof}

\section{Projective breaks and the absolute range}\label{sec:end-D5}\runningguide{Part \thepart\quad\S\thesection\qquad Projective breaks and the absolute range}

We now pass from the marked single-break calculation to the
intrinsic partition of the arithmetic and compact classes. The
last step is to verify the precision estimates at low odd conductor.

\subsection{Quintic descent and the single-break case}

\begin{proposition}[Tame quintic descent at a nonintegral projective break]\label{calcs:D5.17}
Let \(s\) be odd, with \(8e<s<10e\) and \(5\nmid s\).
The classes complementary to \eqref{calc:223a} descend by
the tame quintic construction \eqref{calc:233a}, with the
sign of the permutation induced by Frobenius.

Consequently, for each odd \(s>8e\) there is a bijection
between the isomorphism classes of irreducible four-dimensional
representations of \(W_F\) of minimum Swan conductor \(s\) and
those of supercuspidal representations of \(\GL_4(F)\) of the
same minimum Swan conductor.
It identifies determinants with central characters and preserves
the signed local factors for characters and for tests induced
from the unramified quadratic extension, including all scalar
twists. The remaining rank-two tests concern the classes with
a single projective break and \(8e<s<10e\), both imprimitive
and primitive.
\end{proposition}
\begin{proof}
Let \(8e<s<10e\) be odd, \(5\nmid s\), and restrict to
the complement of \eqref{calc:223a}. Put
\begin{equation*}
\fitmath{.987\linewidth}{T=F(\varpi_F^{1/5}),\qquad E=F(\mu_5),\qquad K=ET,
 \qquad d=[E:F]\in\{1,2,4\}.}
\end{equation*}
Write \(\eta\) for the sign of the permutation of the five
embeddings of \(T\) by Frobenius. Its inertia sign is trivial,
since a five-cycle is even. In the model on the five roots,
Frobenius acts up to translation by multiplication by the
residue cardinality, so \(\eta^d=1\). On compact types use
\begin{equation}\label{calc:233a}
\fitmath{.86\linewidth}{(\beta,\Lambda)\longmapsto
       \left(\beta,\ x\mapsto \eta^{v_{DT}x}
                                  \Lambda(N_{DT/D}x)\right)
                           \quad\text{over }T.}
\end{equation}
Over \(K/E\) the sign is one. For unramified steps use \eqref{calc:232a}.
These operations commute around the square, since \(\eta^d=1\)
and the ramification index five is odd. For characters on the
ground field use the ordinary norm pullback with no sign.

\proofstep{1}{The compact operation and descent of classes}\hypertarget{proofstep:5225001}{} 

The embedded coefficient has grade \(-5s\) over \(T\)
and its increments are multiplied by five. To see this
use the normalized uniformizer, taking a product of a
ground power and a power of the original uniformizer of
odd exponent to get grade one. The quartic remains totally
ramified by coprimality. In particular the normalized
problem has \(j=s,\ e_T=5e\), and by the final paragraphs
of Proposition~\ref{calcs:D5.8} the norm label is ordinary above \(j\).
For the matrix midpoint alone the same calculation works
on any ordinary presentation. A trace from above \(s/2\)
in original grades reaches the original midpoint and all
higher terms have grade \(>s\). The norm transport proof
of \eqref{calc:232a} applies verbatim to \eqref{calc:233a}, since the relative
matrix errors in the new scale have order at least
\(5(s+1)/2\), and the two signs in each comparison agree.
For a nonnormal extension compute the trace sum in the
normal closure using all embeddings over the base field.
The products there are the norm matrices over the original
field. Thus \eqref{calc:233a} is well defined on classes. It is
equivariant for lower twists by the ordinary matrix
calculation at the translated coefficient.

For precision, we give the two descent facts used below.

\noindent\(\bullet\)\enspace In a cyclic totally ramified quintic step \(K/E\)
  every invariant compact class of Proposition~\ref{calcs:D5.8} descends.
  Given a ground central character pulling back to its
  centre, the descent with that centre is unique.

\noindent\(\bullet\)\enspace In an unramified cyclic step of degree \(d\) every
  invariant class in the complement descends, and two
  descents differ by an unramified character of order
  dividing \(d\). This includes the nonintegral scale.

For the first assertion choose a presentation ordinary
above \(s\) over \(K\). Its conjugate polynomials agree
to excess \(4s\) by \eqref{calc:140h} as used in Proposition~\ref{calcs:D5.8}. Average them
over the group of order five. The result has a ground
quartic polynomial with a root of grade \(-s\) in the
original scale. Indeed the constant coefficient retains
its exact valuation, and coprimality gives total
ramification. The translated bounds giving increments
at least \(s\) in the new scale survive the change.
Transport to this polynomial preserves the ordinary
law above \(s\) by \eqref{calc:116d}. The transported label is
invariant by compact separation. It factors through
the norm by Hilbert 90 and extends from the norm
subgroup. The ambiguity consists of the five characters
of the cyclic extension of compact fields. These are
norm pullbacks from the ground quintic by restriction
of Weil characters. On the centre this restriction
of the ambiguity takes fourth powers, bijective on
the corresponding group of order five. This proves
existence with the stated centre. The ordinary law
descends above \(s/5\) by restriction to embedded
principal units and injectivity of fifth powering on
two-power values. Two descents have polynomials agreeing
to excess at least \(4s/5\) in the ground scale, hence
can be transported over the ground field to one coefficient
before testing their labels. This proves uniqueness.

For the unramified assertion use the same argument as
in \eqref{calc:232a}, with two details. At ground Swan \(s_0\)
use ordinary grade \(\lfloor s_0/5\rfloor+1\) and
agreement to excess \(s_0-\lfloor s_0/5\rfloor\)
as in Proposition~\ref{calcs:D5.8}. In this argument one can always take that
ordinary grade, for the shifts used in \eqref{calc:140h} are at
most \(3e\) in the corresponding field and at most
\(\lfloor w/2\rfloor\) by \(3u\ge3s_0/5\) and integrality.
Indeed \(3u\) is integral and the rounding is exactly
that in Proposition~\ref{calcs:D5.8}. To choose an invariant polynomial lift
each invariant coefficient digit by digit using
Teichm\"uller representatives and the ground uniformizer,
so no division by \(d\) is needed. The translated
polynomial bounds persist at this precision, since the
thresholds for the first three coefficients are
\(3s_0/5,2s_0/5,s_0/5\). Remove the prescribed valuation
sign before using Hilbert 90. Norm surjectivity on
each unit group gives the ordinary law and uniqueness
up to unramified twists as in \eqref{calc:232a}.

The corresponding assertions on the Weil side follow
from extension of invariant irreducibles over cyclic
quotients. The wild restriction is irreducible throughout,
the projective condition in Proposition~\ref{calcs:D5.5} is preserved by tame
scaling and the ambiguity is exactly the characters of
the cyclic quotient. The determinant on the quintic
step again singles out a unique descent by fourth
powering.

\proofstep{2}{Compatibility of the two descents}\hypertarget{proofstep:5229684}{} 

Start with a ground class on either side and lift it over
\(T,E,K\) by restriction or the indicated compact maps.
Over \(T,K\) match by Proposition~\ref{calcs:D5.16}, where the Swan is \(5s\)
and the projective break \(s\) is integral. The two matched
classes are compatible under \(K/T\) by \eqref{calc:232a}.
The class over \(K\) is invariant under the full Galois
group by equivariance in \eqref{calc:232a}. Descend it through \(K/E\)
with determinant or centre prescribed by the original
class over \(E\). This descent is invariant under
\(\Gal(E/F)\) by uniqueness.

Descend next through \(E/F\), provisionally with any
choice over \(F\). Its lift over \(T\) agrees over \(K\)
with the specified match over \(T\). Thus over \(T\)
the difference is an unramified twist of order dividing
\(d\). Correct it uniquely by the same unramified twist
over \(F\), since \(T/F\) is totally ramified. Indeed
for an unramified self-twist its value on a uniformizer
has fourth power one by the centre or determinant, and
\(5s\)-th power one by the standard factor over \(T\).
These exponents are coprime. The correcting twist is
trivial after pullback to \(E\) since its order divides
\(d\). The determinant discrepancy
now vanishes since it vanishes after both \(E/F\) and
\(T/F\), of coprime degrees. Indeed the corresponding
powers of the discrepancy are trivial on embedded ground
elements. These choices are forced, so the two constructions
are inverse and commute with lower scalar twists. In
particular the even part of the normal closure does not
cause a sign ambiguity.

\proofstep{3}{Signed comparison and independence of the quintic}\hypertarget{proofstep:5231129}{} 

Let \(Z=Y\chi\) for any scalar character. Its slope is
positive, and its restriction to wild inertia is irreducible.
For the tame permutation of \(T/F\) the determinant is
the unramified character of value \(\eta\).
By local induction and tame twisting as in \eqref{calc:232a},
\begin{equation}\label{calc:233b}
\fitmath{.86\linewidth}{w_T(Z|_{W_T})
          =w_F(Z)^5\,\eta^{\Sw_F Z}.}
\end{equation}
Indeed the induction constant occurs to power four
and has square the permutation determinant at \(-1\),
equal to one. The twisting point has valuation
\(\pm\Sw Z\) with our conductor-one
additive character. For a positive-height scalar alone
the fourth power of its restricted root is the fifth
power of the original fourth power by the same argument.

The compact formula has exactly \eqref{calc:233b}. The embedded
ordinary scalar coefficient \(t\) works after restriction,
by the trace and higher norm estimates on the ordinary
ideal of the scalar character. The trace factors and
scalar norm evaluations take fifth powers. In the lower
order the sign in \eqref{calc:233a} at \(\beta+t\) is
\(\eta^{-5s}=\eta^s\); in the upper order the endpoint
is evaluated on a unit after removal of the ground
factor, and \(4h\) is even. The upper scalar reference
was just checked. Thus the signed comparison over \(T\)
gives equality of the fifth powers over \(F\).
Tame variation agrees already over \(F\) by exactly
the twisting-point argument of \eqref{calc:232a}, now using the
tame restriction formula and \(F^\times\cap U_T^1=U_F^1\).
The fourth-power argument over \(\mathbf Q(\mu_{2^\infty})\)
of \eqref{calc:232a} only used irreducibility on wild inertia and
applies again. This proves equality with signs.

For the unramified quadratic \(H/F\) use \(HT/H\).
Its quintic sign is \(\eta^2\). Thus \eqref{calc:233a} commutes
with the unramified quadratic compact lift, and the
two lifts over \(HT\) are matched by \eqref{calc:232a}. The same
descent of the scalar factors over \(H\) gives the
unramified quadratic inducing tests.

The correspondence does not depend on which fifth
root of a uniformizer is used. To check this for two
choices, pass to a common tame Galois extension of
ramification index five containing both quintics, by
adjoining roots of unity and taking the necessary
unramified extension for the ratio of the uniformizers.
Over this field the two restricted arithmetic classes
are identical. The two compact outputs lift by the
same rule, since the valuation sign over a common
unramified degree \(f\) is \((-1)^{f-1}\eta^f\).
They coincide there by \eqref{calc:232a}. The two compact polynomials
therefore agree to excess at least \(4s\) in that scale
by choosing ordinary presentations above \(s/5\) over
\(F\) and lifting them as above. Hence they agree over
\(F\) at least to the matrix midpoint. Transport to a
common coefficient and use the signed scalar comparison
already proved and compact separation. This gives the
same compact class, proving independence in both directions.

For \(s>10e\) the assertion follows from Corollary~\ref{calcs:D5.1}.
For \(8e<s<10e\), Propositions~\ref{calcs:D5.3} and~\ref{calcs:D5.4}
treat the classes in \eqref{calc:223a}. On the complement we
apply Proposition~\ref{calcs:D5.16} if \(5\mid s\) and the
quintic descent just proved otherwise. Since \(s\) is odd,
these cases exhaust the range.
\end{proof}

\begin{proposition}[Reduction of the single-break rank-two tests]\label{calcs:D5.18}
For the remaining rank-two comparisons in
Proposition~\ref{calcs:D5.17}, it suffices by odd-degree
descent to treat the following data and all their scalar twists.
Let \(j\) be odd with \(8e<5j<10e\), and suppose that
\begin{equation}\label{calc:234a}
 s=5j,\quad Y=\Ind_{D/F}\theta,\quad T=\Ind_{H/F}\xi,\quad
 b=\Sw T\ge 3\operatorname{break}(H/F).
\end{equation}
Here the two quadratic steps in \(D/R/F\) both have break \(j\),
and \(H/F\) has the least break among quadratic extensions
from which \(T\) is induced. The coefficient and label for
\(Y\) are those of Proposition~\ref{calcs:D5.6}.
\end{proposition}
\begin{proof}
Make the scalar moves of \eqref{calc:149a}, using Proposition~\ref{calcs:D5.17} and the
rank-two correspondence. First take \eqref{calc:233a} if necessary.
On the normalized projective group with integral break
there are fifteen Lagrangian planes, each containing
three lines. Frobenius permutes this odd set of flags,
so after an odd unramified extension it fixes a flag.
By the line construction of Proposition~\ref{calcs:D5.14}, one obtains the
quartic induction. For the plane \(L\) of this flag the
translation group of the four weight lines is \(G/L\simeq L^\vee\).
The invariant line in \(G/L\) gives two blocks of size two,
hence a quadratic intermediate. The linear part of Frobenius
on \(G/L\) has order at most two, since it fixes a line over
\(\mathbf F_2\). Thus after an auxiliary unramified extension
of degree at most two the permutation image is the translation
group, with single break \(j\). The quotient and subgroup
rules give break \(j\) for both quadratic steps. These breaks
are unchanged on removing the auxiliary extension, which
serves only to compute ramification.
If the odd-Swan quadratic core is still primitive, use the
rank-two cubic construction recalled in the proof of
Proposition~\ref{calcs:D1.52}. Tame restriction scales both
breaks by the same ramification index. A quadratic field of least inducing break
for the test gives the displayed inequality by the rank-two
bound preceding Proposition~\ref{calcs:D2.16}. Wild irreducibility gives the single-coset
restrictions and the same minimum slopes.

At the quintic and unramified steps the compact
source lift is \eqref{calc:233a} or \eqref{calc:232a}, respectively. Choose the
presentations separately at each step. Upon choosing the flag,
Proposition~\ref{calcs:D5.14} identifies the compact class.
Use the coefficient and offset of the chosen inducing character
and the genuine label of Proposition~\ref{calcs:D5.6} at its displaced
root \(\gamma\), before making the label ordinary.

For the final cubic \(K/F\), retain this inducing line and
put \(\rho=e(K/F)\). The trace and Newton identities in
step~(1) of the proof of Proposition~\ref{calcs:D3.50}, with character
Swan \(2j\), give the ordinary coefficient \(\beta\) on
\(U_{DK}^{\rho j+1}\) for \(\theta\circ N_{DK/D}\) and the same
offset down to grade \((\rho j+1)/2\). Apply \eqref{calc:189c}
to the equidistant arithmetic field \(D\) with \(u=j<2e\).
The same \(D_2,D_4\) preserve the displaced polynomial exactly,
so the new compact label can be taken at the embedded \(\gamma\).
This uses only the lower bound on the compact increments,
allowing cancellation in the derivative. For rank two use
Proposition~\ref{prop:tamelabel} at every step.

Let \(m\) be the degree of any one step. In the presentations
chosen for that step at the same embedded coefficient, the
principal-unit label values on embedded arguments are the
\(m\)-th powers of the ground ones. For the source at the first two steps
this is immediate. At the last step repeat \eqref{calc:189e} using
the signed scalars of Proposition~\ref{calcs:D5.14}. In rank two this follows at
every step from the tame norm formula preceding
\eqref{calc:182a}. To see explicitly how the
permutation sign cancels on the two scalar lines,

for a source of even rank \(n=2,4\) and odd Swan \(S\)
the additional factor on the arithmetic standard root
is the tame permutation sign at the twisting point.
For our steps this character is unramified, of value
\(\eta_m\) on a uniformizer. The induction constant to
power \(n\) is one since its square is the determinant
at \(-1\). The extra factor is \(\eta_m^S\) below,
also at zero, and one above, where the Swan is \(nh\).
Thus it cancels on dividing lower endpoints by the zero
endpoint. In the upper endpoint the scalar reference
raised to power \(n\) obeys the power rule for the same
reason. This proves the principal-unit assertion on
both normalized lines, hence on the required units
by \eqref{calc:107q} and the rank-two valuation basis. In using
a ground scalar translate the same calculation holds
for the translated label by norm transitivity.

Divide by the references of \eqref{calc:170a}. The calculation
following \eqref{calc:189e} gives the \(m\)-th power rule for the
compact quotients. In particular, write \(C_F\) for this quotient,
suppressing the test and the scalar. At the odd unramified
step \(K/F\), let \((\gamma_0,\widetilde\Lambda)\) be the lift
by \eqref{calc:232a} of a presentation \((\gamma_0,\Lambda_0)\)
of the ground core, and
let \((\gamma,\Lambda)\) be the presentation from the flag over \(K\).
Then
\[
 C_K(\gamma,\Lambda)=C_K(\gamma_0,\widetilde\Lambda)
                   =C_F(\gamma_0,\Lambda_0)^m .
\]
The first equality holds because Propositions~\ref{calcs:D5.16}
and~\ref{calcs:D5.14} give the same compact class over \(K\),
including its reference factor. Only the second equality uses
embedded label values. The arithmetic quotients take the same
powers by
Lemma~\ref{calcs:D3.49}, for either strict order of the slopes. The determinant normalization
of the lower factor and \cite[4.2]{DeligneHenniart} as used in
Proposition~\ref{calcs:D1.52} put these quotients in two-power roots. Consequently
one can remove every odd power. Restoring the matching
references proves \eqref{calc:234a}. No sign is inferred from a
restriction of even degree.
\end{proof}

\begin{lemma}[Unit lists at the critical threshold]\label{calcs:D5.19}
In the setting of \eqref{calc:234a}, put
\(I=j/2\), \(u=I/2\), \(D_0=5I/2\),
\(g=|D_0+vd|>0\), and \(\epsilon=u-g\).
The normalized quadratic test polynomial admits a unit
list with line gaps at least \(g\), preserving the first
two scaled Hasse derivatives and the first three elementary
coefficients through weight \(I\). If \(B+g>u\), its
source supplement is
\[
 \mathcal R(Q(\beta))=
 \psi_F\!\left(-\frac{C_4n_d}{P(0)+n_d^2}\right),
 \qquad n_d=N_Hd,
\]
with the dominant monomial removed. For
\(B\le2\epsilon\), \(B<I-\epsilon\), the full line
supplements and their products are exactly
\eqref{calc:235b}--\eqref{calc:235c}.
\end{lemma}
\begin{proof}
We use \eqref{calc:234a}, \(I=j/2,\ f=u=I/2,\ A=3I/2,\ D_0=5I/2\).
In \eqref{calc:212a}--\eqref{calc:220a} we now have \(2u=I\) and \(e>I\).
Write \(B\) for half the least test break, use \(d=c+q\)
and \(Q(X)=N_H(X+d)\) as there, and put
\(g=|D_0+v d|>0,\ \epsilon=u-g\).
All weights here are in ground valuation. We record the
critical replacements for the equal-increment scalar
steps, independently of localization in the joint integral.

\proofstep{1}{Removing the dominant monomial}\hypertarget{proofstep:5240955}{} 

Divide \(Q\) by \(X^2\) for \(-v d<D_0\) and by \(n_d=N_Hd\)
otherwise. The result has form \(1+L+N\), with linear
and quadratic increments of weights at least \(g+B,2g\)
respectively. We use a signed list of normalized unit lines
\(1+z_i/X\) or \(1+X/z_i\), with ground units, as in Proposition~\ref{calcs:D5.6}.
Through weight \(I\) every line can have gap
\(g_i=|D_0+v z_i|\ge g\). Indeed the only nonground
even grades below \(2g\) would have to arise from a
quadratic increment or from products of increments.
Neither occurs there. More explicitly, divide successively
by a unit matching the first nonzero digit of the increment.
At weight \(l/4\) with \(l\) odd, exactly one of \(X,X^{-1}\)
can be scaled to that weight, since \(4D_0\) is odd.
At \(l\equiv2\bmod4\) use the square of such a line at
weight \(l/8\ge g\). Its doubled term is invisible since
\(e>I\), and residue squaring is bijective. The grades
\(4\mid l\) use ground units. Each division strictly
raises the weight and respects the lower bound \(g\). One may complete the list
exactly on the arithmetic field by \eqref{calc:107q}; for the
calculations through \(I\) no completion is necessary.
The same argument applies at the squared reference when
the scalar dominates.

Here the first two scaled Hasse derivatives of the unit
list, and the elementary coefficients through degree three
at \(X(1+Z)\), can be computed from the normalized \(Q\)
through weight \(I\), in the algebra \(X^4=P_0\).
Indeed on replacing \(X^{\pm4}\) by \(P_0^{\pm1}\)
the relative error has weight at least \(I\).
The same bound holds for the first three coefficients
of the error series, since the three intermediate
binomial coefficients are even and \(e>I\).
Every such replacement in a unit increment carries
an additional positive weight. The valuation basis
detects agreement of the four Laurent coordinates,
and the truncated algebra has characteristic two.
This proves the claimed precision including weight
\(I\). The unnormalized series is obtained by restoring
the dominant monomial. In particular for \(X^2\)
one restores the factor \(1+Z^2\), exactly as for
two zero shifts. Those shifts have no supplementary
factor. Under transfer to the compact field the two
units correspond by Proposition~\ref{calcs:D5.6}, also for inverse powers
by the strict gain just proved. Thus the normalized
source evaluation uses precisely \(r_0\) and
\(\mathcal R\) of \eqref{calc:225b}, with the two scalar
endpoints in the divisor of \eqref{calc:170a} when \(q\ne0\).

\proofstep{2}{Unit evaluation with large trace gain}\hypertarget{proofstep:5243153}{} 

If \(B+g>u\), the preceding unit calculation gives
\begin{equation}\label{calc:235a}
\fitmath{.86\linewidth}{\mathcal R(Q(\beta))=
                 \psi_F\left(-C_4\,\frac{n_d}{P_0+n_d^2}\right).}
\end{equation}
Here evaluation means the unit evaluation with the dominant
monomial removed. Indeed use \eqref{calc:144n} as in \eqref{calc:218f}.
In the lower order restore the two zero shifts before
computing the elementary coefficients. Thus the series
comes from the quadratic itself and the third coefficient
vanishes through order \(I\).
The first and third elementary coefficients have order
\(>u\). The power sums through degree four vanish through
order \(u\), giving the strict inequalities in \eqref{calc:144k}
for the two arguments and the cubic as in \eqref{calc:218f}.
In the fourth-power identity the replacements involving
\(b_{z_i}^4\) have strict gain over \(I\) by \eqref{calc:225d}:
both \(T_i^3(1-T_i)\) and \(T_i(1-T_i)^3\) have positive
weight. The expression through order \(I\) is
\begin{equation*}
\fitmath{.987\linewidth}{e_2(1+e_1+e_2)
               =\frac{\beta^2 n_d}{Q(\beta)^2}
               \equiv \frac{\beta^2 n_d}{P_0+n_d^2}.}
\end{equation*}
The squared linear term gains \(2(B+g)>I\). In replacing
\(\beta^4\) the numerator already has weight \(2g>0\)
relative to the denominator, and so the error has order
\(>I\). Thus the last adjunction in \eqref{calc:218f} is strict,
as \(-\epsilon/2>-I/4\). This proves \eqref{calc:235a}.
For \(g\ge u\) with \(-v d>D_0\) it is \eqref{calc:212b},
since at \(g=u\) only the leading digit contributes.
For the squared scalar reference the doubled linear
term has gain \(e> I\) directly.

\proofstep{3}{The full scalar list with its linear term}\hypertarget{proofstep:5244850}{} 

Suppose \(B\le2\epsilon,\ B<I-\epsilon\), so that
\(0<\epsilon<I/2\). In \eqref{calc:196a} take
\begin{equation*}
\fitmath{.987\linewidth}{d_1=D_2,\quad r_i=b_{z_i}^2,\quad
     \rho_{z_i}=D_4 b_{z_i},\quad K=C_4,\quad
     \delta_i=\rho_{z_i}/(\beta+z_i).}
\end{equation*}
For each line the exact replacement for the supplementary
calculation of \eqref{calc:196a} is
\begin{equation}\label{calc:235b}
\fitmath{.86\linewidth}{\mathcal R(z_i)=
 \frac{\psi_F(C_4 z_i^2/P(-z_i))\,
       \psi_D(-D_2^3 b_{z_i}^6/(3(\beta+z_i)^2))}
      {Q_\theta^0(-\delta_i)\,Q_0(-r_i\delta_i)} .}
\end{equation}
Put \(y_i=r_i\delta_i\). For a nonzero shift of height
\(h_i=-v z_i\), the denominator has order \(-\max(D_0,h_i)\), so
\[
 v\delta_i\ge a_1=I/2-\epsilon/4,\qquad
 v y_i\ge a_2=-A/2-\epsilon/4 .
\]
Thus \(v\delta_i>I/4\) reaches the source refinement. Keep
\(Q_0(-y_i)=\psi_F(-E_2(y_i))\psi_D(-D_2y_i)\) intact,
since \(y_i\) need not lie in the second adjoint domain.
Multiplying \eqref{calc:144i} by the denominator in
\eqref{calc:235b} cancels the linear terms. Apart from the cubic
the product is
\[
 \psi_D(\beta\delta_i^2)\,
 \psi_F(-z_iE_2(\delta_i)-E_2(y_i)).
\]
By \eqref{calc:144d} the minor exponent can be replaced by
\(-2E_2(y_i)=\Tr_D(y_i^2)-(\Tr_D y_i)^2\), with margin
\(2v y_i+2I>0\). The trace square vanishes in the phase
since \(v y_i+A>0\), and replacing \(y_i^2\) by \(z_i\delta_i^2\)
has margin \(2v y_i+I+A>0\). This gives the exponent
\((\beta+z_i)\delta_i^2=D_4(D_4r_i/(\beta+z_i))\) in \(D\).
The inner argument has order at least \(-I/4+g_i/2>-I/4\).
Apply \eqref{calc:144b} and replace \(N_D r_i\) by \(z_i^2\)
using \eqref{calc:144c}, with relative precision \(I>2\epsilon\)
at order at least \(-2\epsilon\). This proves \eqref{calc:235b},
also immediate at zero.

Multiply \eqref{calc:235b} with all list multiplicities. The first
numerator factors and the cubics give respectively
\begin{equation}\label{calc:235c}
\fitmath{.86\linewidth}{\psi_H\left(\frac{C_4 d^2}{P(-d)}\right),\qquad
 \psi_E\left(-\frac{D_2^3 r_d^3}{3(\beta+d)^2}\right).}
\end{equation}
Here \(E=DH\) is the tensor algebra of the joint
calculation and \(r_d\in RH\) is as in \eqref{calc:127d}.
In the list of linear factors include the zero shift of
multiplicity \(-1\) from each \(1+z_i/X\), as well as the
restored dominant monomial of step~(1). For \(0\le l\le3\) put
\[
 S_l=\sum_i\frac{m_i z_i^l}{P_0+z_i^4},\qquad
 S_l'=\Tr_{H/F}\frac{d^l}{P_0+d^4}.
\]
The first scaled derivative divided by the product is
\(P_0S_0+S_1X^3+S_2X^2+S_3X\) in the truncation of step~(1).
For \(Q\) it has the same expression with primes. Hence
\(v(S_l-S_l')>(4-l)D_0+I\). Replacing \(P_0+z^4\) by
\(P(-z)\) for \(z=z_i,d\) costs relative order \(>I\),
since the quadratic term gains \(I+2g_z\), with
\(g_z=|D_0+v z|\), and the odd terms gain at least \(A\).
The first formula of \eqref{calc:235c} follows at \(l=2\)
since \(2D_0+I=6I\) and \(v C_4\ge-6I\).
Its exponent has order at least \(-2\epsilon\), so the phase
is a sign.

For the cubic put \(T(z)=r_z^3/(\beta+z)^2\), with
\(r_{z_i}=r_i\), and write \(S=\sum_i m_i T(z_i)\),
\(S'=\Tr_{E/D}T(d)\). For \(z\ne0\),
\(2vT(z)\ge D_0+g_z\). In squaring either sum all doubled
products and the corrections \(m_i^2-m_i\) thus vanish through
order \(D_0+I\), since \(e>I\). At this precision replace
\((\beta+z)^4\) by \(P_0+z^4\), using the relative gain
\(I\) and \(g_z>0\). On the ground lines \eqref{calc:144c}
likewise replaces \(r_i^6=b_{z_i}^{12}\) by \(z_i^3\), giving
\(v(S^2-S_3)>D_0+I\).
On the conjugate lines the remaining error is
\[
 \Tr_{RH/R}\left(\frac{r_d^6-d^3}{P_0+d^4}\right),
\]
since the fraction already belongs to \(RH\).
By \eqref{calc:127a}--\eqref{calc:127d} its order after trace
is at least \(D_0+g+(I-B/2)+B/2>D_0+I\).
Thus \(v((S')^2-S_3')>D_0+I\). Using \(l=3\) and the
same bound on \(2SS'\) gives
\(v(S-S')>(D_0+I)/2>3I-A\). This kills the difference
against \(D_2^3\) and proves the second formula of \eqref{calc:235c}.

\proofstep{4}{Critical unit projection and Newton sums}\hypertarget{proofstep:5249055}{}  All orders here are ground orders. The same projection argument works in \eqref{calc:196b}, \eqref{calc:218f}. Put \(T_i=X/(X+z_i)\) with signed multiplicities, and write \(e_r\) for the coefficients of \(\prod(1+T_i Z)^{m_i}\) through degree three, with the dominant monomial restored. In the truncated algebra through weight \(I\), a positive-weight Laurent term multiplying the relation \(X^4-P_0\) or its first three scaled Hasse derivatives kills the error, including at the endpoint. This follows since the error already has weight at least \(I\), and in degrees one to three the leading fourth power has binomial coefficients divisible by two. For the trace-large case \(v(e_1)>I/2,\ e_3=0\) in this truncation. Newton's identities give \(v(p_1),v(p_3)>I/2\) and \(p_2,p_4,p_6=0\) there, where \(p_r=\sum m_iT_i^r\). Thus the fourth-power expression of \eqref{calc:144l} reduces to \((1+e_1)e_2+e_2^2\). The total first and second arguments in \eqref{calc:144k} have orders strictly greater than \(I/2,-3I/4\), respectively, by \(3D_0/4+I/8-A=I/2,\ D_0/4+I/8-A=-3I/4\). For the cubic the strict bound is \(D_0/2+I/4-3I=-A\). The improvement from weak to strict comes from the power sums and the additional positive weights in the fourth-power replacements, so the open domains of the adjoints suffice.

For the full list in step~(3) we have \(v D_4=-A\),
since the norm phase in \eqref{calc:144b} is nontrivial
on units by residue fourth powering. The two polar terms of
\eqref{calc:196b} have orders at least \(-A-\epsilon/2\).
After division by \(D_4\) both are strictly above \(-I/4\),
and \(I>2\epsilon\) suffices in taking norms. The pair sum
is determined by the constant coordinate of the second
divided derivative after division by the product, plus
\(P_0(S_2S_0+S_1^2)\) as in \eqref{calc:196b}. This includes
the repeated terms \(\binom{m_i}{2}\) for signed multiplicities.
Thus it can be evaluated on \(d,\bar d\).

In \eqref{calc:196g} the test inputs after multiplication by
\(b_{z_i}\) have fourfold order at least \(-u-\epsilon>-I\).
Hence \eqref{calc:144b} applies. The losses on the two dual
ideals are \(3D_0+u+\epsilon,\ D_0+u+\epsilon\), strictly
within the precisions of \(S_1,S_3\). The substitutions
of \(z_i^2,d^2\) for \(N_Dr_i,N_{E/H}r_d\) gain at least
\(I,2\Gamma\), respectively, with \(2\Gamma>I\).
Once the joint adjoint is established, the polar factor
in \eqref{calc:196b} therefore cancels the relative norm
phase in \eqref{calc:196e}. The product of the denominators
in \eqref{calc:235b} is exactly \(\Psi_E^0(-\delta)\)
by \eqref{calc:196h}.
\end{proof}

\subsection{Upper ranges and the joint integral}

\begin{proposition}[Upper ranges at the common projective break]\label{calcs:D5.20}
For an inducing pair of Proposition~\ref{calcs:D5.11} with the two
source breaks \(j=2I\), use the displaced polynomial and
prescribed label of Proposition~\ref{calcs:D5.6} and \eqref{calc:228b}.
After the scalar moves, put \(k_d=-v(c+q)\),
\(M=\max(k_d,D_0)\), \(g=|D_0-k_d|>0\), and
\(\epsilon=I/2-g\). The signed comparison holds when
\begin{equation}\label{calc:236a}
 M\ge3I,\qquad\text{or}\qquad M<3I\text{ and }B>2\epsilon.
\end{equation}
Both depth orders and dominating scalars are included.
\end{proposition}
\begin{proof}
Work on an inducing pair of Proposition~\ref{calcs:D5.11}, with the two quadratic
steps of the source of break \(j=2I\), and a ramified test
of break \(2B\), height \(t\ge3B\), after the scalar moves.
We use the arithmetic polynomial \(P\) and the actual displaced
polynomial \(P_*=P+C_2 X^2-C_4 X\) of Proposition~\ref{calcs:D5.6}, before the
change making the label ordinary. Its prescribed label satisfies
\eqref{calc:228b}. The compact increments are at least \(j\). Its trace
and second-minor gains are at least \(A=3I/2,I\), respectively,
by Proposition~\ref{calcs:D5.8}. Here
\begin{equation*}
\fitmath{.987\linewidth}{D_0=5I/2,\qquad u=I/2,\qquad I<e<5I/4,\qquad
 D_0>2B,\qquad A>B .}
\end{equation*}
Put \(k=\max(D_0,h)\), \(d=c+q\), \(k_d=-v d\),
\(M=\max(k,t)\) as in \eqref{calc:212a}, so \(q=0\) or
\(M=h>\max(t,D_0)\). 
We record the changes to \eqref{calc:212a}--\eqref{calc:213a}, in particular where
the old strict estimates at \(u<I/2\) become equalities.

For the two unit labels use \eqref{calc:235a}, since \(B+g>u\)
in both ranges. In the first range \(g\ge u\) this is
exactly \eqref{calc:212b}, and in the second it is \eqref{calc:213b}.
At a dominating scalar one uses
\((n_d/q^2)(Q(X)/n_d)/(1+X/q)^2\), so that the denominator
really is the squared reference. The prescribed law
at the original displaced coefficient is \eqref{calc:228b}.

\proofstep{1}{Test and compact estimates}\hypertarget{proofstep:5254651}{} 

We use \eqref{calc:228b} wherever \eqref{calc:212a}--\eqref{calc:213a} use \eqref{calc:145a}.
For \(V_*=\alpha(\gamma+q)/Q(\gamma)\) its order
\(M-2B+M-k\) is \(>I\) in the first range and \(>5I/6\)
in the second. In the latter estimate equality at \(M=D_0\)
is excluded by \(D_0\ne3B\). Both arguments therefore reach
\eqref{calc:228b}, and in the first range its defect is trivial.
The two test quotients are one by \eqref{calc:170b}. For \(t<4B\)
the differential uses \(A>B\) and \(M\ge3B\), with the strict
upper gap at equality. Explicitly when \(k<t\), put
\(\delta=t-k,\ r=t-2B\). In \eqref{calc:154c} the two gains are
\(u=B,\ v=\min(I,B)\) as lower bounds. Thus \(r+3\delta+B>2B\) and
\(2r+\delta>t-B\) even for \(k\le3B\), as in \eqref{calc:193c}.
For \(t>4B\) use the common coefficient.

For \(M\ge3I\) and a dominating scalar the replacement
of \(E_2(V_*)\) by \(E_2(V)\) cannot be justified merely
by the original excess \(2D_0-4I=I\) if \(B>I\).
Instead normalize both polynomials at \(X=qZ\), dividing
by \(q^4\). The changes have excesses at least
\(2M-4I,3M-6I\), both strictly above \(4B-M\) by
\(M>3B,\ M\ge3I\). The scaled multiplication matrices of
\(q V_*/\alpha,q V/\alpha\) are integral with integral
denominator inverses, since the scaled polynomials reduce to
\(Z^4\) and the denominator at zero is a unit.
Thus the second minors agree through order \(M\) after
restoring the two factors of order \(M-2B\). The compact
correction is the one in \eqref{calc:212a}, with all higher scalar
terms killed by \(3(M-2B)>M\). In the second range
\(B<I\) and \(M+I>4B\), giving exactly \eqref{calc:213c}.
For the test displacement and constant projection use
\eqref{calc:212c}, \eqref{calc:213d} unchanged. In \eqref{calc:213d} with \(q\ne0\),
\(a_0=I-B>v_0/3,\ B>2v_0\), where \(v_0=3I-M\);
thus \(v_0<3I/7\) and \(I-3v_0+2a_0>0\).

\proofstep{2}{Joint localization and the endpoint fourth norm}\hypertarget{proofstep:5256545}{} 

We give the expansion used here and in
Proposition~\ref{calcs:D5.21} on the arithmetic field.
For \(B<I\) take \(W=A+B/4,\ \Gamma=I-B/2\) and
\(z_E=\beta+d\). Let \(\Psi,\mathcal A\) be the formal
and actual integrands of \eqref{calc:157d}, using the actual
offsets. On the ideal
\[
 x=v y\ge M/2-I,\qquad x>I/4
\]
we have, with \(T_i=e_{i,E/H}(y)\) and
\(\chi_H=\chi\circ N_{H/F}\),
\[
 \frac{\mathcal A(y)}{\Psi(y)}
   =\psi_E(-z_Ey^3/3)\,
     (\xi\chi_H)(1+T_4)^{-1}\,\psi_F(-qN_HT_2).
\]
Here we omit the scalar factor for \(q=0\).
Indeed \(M\le2x+2I\) gives
\[
 4x+A>M,\qquad 5x+W>M,\qquad 6x+I>M,\qquad
 3x+W+\Gamma>M .
\]
Write \(T=\Tr_{E/D}y,\ N=N_{E/D}y\). Then \(vT>I/4\)
reaches grade \((j+1)/2\), and \(vN>I/2\) is ordinary.
Since \(4x+A>M\), we may replace \(N/(1+T)\)
by \(N-TN\) in the trace phase. The trace-square identity leaves the source ratio
\(\psi_D(\beta TN-\beta T^3/3)=\psi_E(-\beta y^3/3)\).

By \eqref{calc:157c} the first three test minors have orders at
least \(x+W-B,2x+\Gamma,3x+W-B\), all \(>(M-B)/2\).
After factoring out \(1+T_4\), products with its increment
are killed by \(5x+W,6x+\Gamma+B>M\).
The quadratic phase retains \(-cT_2\). In the third
Newton identity the product \(T_1T_2\) and the trace
cube are killed by \(3x+W+\Gamma>M\) and
\(2(W-B)\ge\Gamma\). This gives the test cube.

For the scalar write \(S_i=e_{i,E/F}(y)\). The first three
orders are at least \(x+W,2x+I,3x+W\), all \(>M/2\),
since \(\min(\Gamma+B,2(W-B))\ge I\).
In \(N_H(1+\sum_{i=1}^4 T_i)\) factor out \(N_H(1+T_4)\)
as a full unit. The remaining degree-four terms are
\(N_HT_2\) and \(\Tr_H(T_1\overline T_3)\).
The first has order at least \(4x+2\Gamma>M/2\);
the second is killed by \(4x+2W-B>M\).
Degrees five through seven have orders at least
\(5x+W,6x+I,7x+W\), respectively, by the same products.
The removed unit has increment of order at least
\(\min(4x+B,8x)\). Its products with \(S_1,S_2,S_3,N_HT_2\)
are killed by \(5x+W,6x+I>M\) and \(2\Gamma>I\).
The trace-square and third Newton identities now give
the displayed quotient, including the full degree-eight
term in the removed unit.

For \(M\ge3I\) the cases of \eqref{calc:212a} use the arithmetic field.
At \(B>I\) apply the direct average in step~(2) of
Proposition~\ref{calcs:D4.34}, since \(M\ge3B>D_0\) and \(B<A\).
For \(B\le I,\ M>3I\) use the stationary-set estimates of
Lemma~\ref{calcs:D4.35} for \eqref{calc:157c}--\eqref{calc:157h},
and for \(M=t=3I\) use
\eqref{calc:212d}--\eqref{calc:212f}, including the possible split algebra.
The arithmetic trace reaches the refinement group in the proof of Proposition~\ref{calcs:D5.6}
on \(v x\ge M/2-I\), since \(M/2-I\ge I/2>I/4\),
and \(2(M/2-I)>(M-A)/2\).
The endpoint proof uses \(M-D_0=I/2>0\) for the norm
denominators, never \(u<I/2\). In particular all three terms
of \eqref{calc:212e} at \(B=I\) are retained.
In particular at \(B=I,\ \ell=0\) strict ordinariness
of the test trace at the centre follows by testing
\eqref{calc:157e} at \(y=b'/z_E,\ v b'\ge-(M+B)/2\)
over \(H\). These inputs lie above \((M-W)/2\);
the margins on products are \(A-B,I,2A-B>0\),
so closed-ideal duality gives \(vT_1(x_*)>(M-B)/2\)
also at \(M=3I\).

Finally let \(M<3I,\ B>2\epsilon\), hence \(B<I\).
We use \eqref{calc:213a} with \(\lambda=M-k_d,\ a_0=I-B\),
\(v_0=3I-M\) and
\begin{equation*}
\fitmath{.987\linewidth}{X=(I-v_0)/2,\qquad X'=X+\min(\lambda,a_0/2)/2,\qquad
 V_0=X+a_0/4,\qquad Y=(M-W)/2 .}
\end{equation*}
To see that the centre estimate is independent of the
earlier cutoff on \(s\), test \eqref{calc:157e} on
\(v y>(M-A)/2>Y\). Substituting \(T_2(r_d y)\)
for \(d T_2(y)\) has margin at least
\(2I-B+B-A=I/2\) by \eqref{calc:127d}.
In \eqref{calc:148h}, \(v(r_d y)>-A/2+\lambda/2\)
kills the relative norm after trace and puts the trace to
\(D\) in \eqref{calc:144b}. The two \(H\)-representatives
in \eqref{calc:157f} divided by \(z_E\) have order at least
\(X+a_0\). Duality therefore gives
\[
 v(x_*-D_2 r_d/z_E)\ge M-W-(M-A)/2=V_0,\qquad
 v(D_2 r_d/z_E)\ge X+\lambda/2 .
\]
We use \(X'\) in the product bounds for both the centre and
the residual ideal, since \(Y>V_0\ge X'\).
The only new case of equality in the old loose bounds is
\(M=D_0,\ v_0=I/2\), when \(q=0,\ \lambda=g>0\)
and \(X'>X=I/4\). In fact
\begin{equation*}
\fitmath{.987\linewidth}{4X'-(M-A)=I/2-v_0+4(X'-X)>0,\qquad
 6X'+I-M=I-2v_0+6(X'-X)>0.}
\end{equation*}
Also \(8X'-M>-v_0,\ 4X'>2v_0\), and the trace reaches
the source refinement. The cube margin is
\((B/2-v_0+3\min(\lambda,a_0/2))/2>0\) by
\(B>2\epsilon\) or \(I/2+a_0>v_0\), respectively.
Thus both stationary sets reach the expansion above.
On \(v y\ge Y\) the quotient is one. Indeed
\[
 4Y+B-k_d=B/2-\epsilon>0,\qquad
 8Y-M=3M-4W>0,\qquad
 2Y+\Gamma-M/2\ge3(I-B)/4>0 .
\]
Here \(k_d=-v d\), and the cube vanishes by \(3Y+W-M=Y\).
The open ideal \(v y>Y\) therefore selects the coset
of \(x_*\) modulo \(v y\ge Y\) in both integrals,
by the two translations of \eqref{calc:148a}.
The middle fourth-norm gain \(\Gamma+a_0/2\) exceeds
\(a_0+\epsilon\) by \(I/2-\epsilon=g>0\).
Thus \eqref{calc:213e} still holds. For \(\epsilon\ge0\) the
adjunctions in \eqref{calc:213f}--\eqref{calc:213g} need \(I,B>2\epsilon\),
both strict. For \(\epsilon<0\) the factor is trivial.
The common calculation following \eqref{calc:213g} uses
\(v_0=\epsilon<I/2\) when \(q\ne0\), since \(M>D_0\)
then. The same \eqref{calc:219b} gives the discrepancy in \eqref{calc:228b}. This proves \eqref{calc:236a}
with the same normalized signs as in \eqref{calc:212a}--\eqref{calc:213a}.
\end{proof}

\begin{proposition}[The remaining joint integral at the critical threshold]\label{calcs:D5.21}
Under the simultaneous assumptions of \eqref{calc:234a},
with the critical unit-list notation of \eqref{calc:235a},
the signed comparison holds for \(B\le2\epsilon\),
including all scalar translates. The compact coefficient
need only have increments at least \(j\), with the
prescribed label at the actual displaced polynomial.

Consequently, for every odd minimum Swan conductor \(s>8e\),
the bijection of Proposition~\ref{calcs:D5.17} preserves all
signed local factors for tests of ranks one and two, including
all scalar twists.
\end{proposition}
\begin{proof}
We use \(D_2,D_4\) of \eqref{calc:144b}, \(K=C_4\), and \eqref{calc:228b}
at the actual displaced polynomial. Its root need only
have increments at least \(j\). Thus the compact trace
and second-minor gains are at least \(A,I\), respectively.

Write \(k_d=-v d,\ M=\max(k_d,D_0),\ \lambda=M-k_d,\ \sigma=M-D_0,\ g=\lambda+\sigma,\ m=M-A\).
Here
\begin{equation*}
\fitmath{.987\linewidth}{0<\epsilon<I/2,\quad k_d=3I-\epsilon-2\lambda
      =2I+\epsilon+2\sigma,\qquad m=I+\sigma .}
\end{equation*}
In fact \(B<2\epsilon\). Indeed \(B<I<e\), so the
quadratic break \(2B\) is odd, while \(2\epsilon\)
is integral by \(4D_0=5j\) odd and \(2k_d\) integral.
Put
\begin{equation*}
\fitmath{.987\linewidth}{b_0=\max(B,\epsilon),\quad X=(I-\epsilon)/2,\quad
 Y_-=m/2-b_0/4,\qquad Y_+=m/2+(b_0-B)/4 .}
\end{equation*}
As \(B<I\), \eqref{calc:127a}, \eqref{calc:127d} give
\(r=B/2,\ \ell=B/4,\ W=A+\ell,\ \Gamma=I-B/2\).
We use \(z_E=\beta+d,\ z_D=\beta+N_{E/D}r_d\) and
\(x_a=D_2r_d/z_E\). The strict bounds for localization are
\begin{equation*}
\fitmath{.987\linewidth}{vx_a\ge X>I/4,\qquad
 2(Y_--X)=\epsilon+\sigma-b_0/2>0,\qquad
 Y_-+Y_+=M-W .}
\end{equation*}
In particular the source refinement on grade \((j+1)/2\)
of Proposition~\ref{calcs:D5.6} suffices. Its norm increment is ordinary by
\(4X-m=g+\lambda>0\). All uses of \eqref{calc:194c} on the joint
side follow from \eqref{calc:144b}, \eqref{calc:144c}, with the domain
\(4v y+v z>-I\) for \(\rho_z=D_4 b_z\), and with
relative norm precision \(I>2\epsilon\).
At one the norm conversion therefore holds on
\(v x\ge-A-\epsilon/2\).

Both \(x_a\) and the ideal \(v y\ge Y_-\) reach the
expansion proved in Proposition~\ref{calcs:D5.20}, since
\(X=M/2-I+\lambda/2>I/4\). To identify the formal
centre throughout this ideal put \(T=\Tr_{E/D}\),
\(G=d_H(q)-d_H(1)r_d\), with \(d_H(0)=0\).
We have the common formula
\[
 \begin{aligned}
 \Psi^0(y)&=\Psi(y)\psi_E(D_2r_dy)\\
 &=Q_\theta^0(Ty)Q_0(T(r_dy))
    \psi_D(-z_DN_{E/D}y)\,\psi_E(-G y).
 \end{aligned}
\]
In fact the test and scalar traces are ordinary, so
the trace-square identities on this closed ideal give
\[
 \Psi(y)=Q_\theta^0(Ty)\psi_D(-\beta N_{E/D}y)
           \psi_H(-dT_2(y))\psi_F(-qN_HT_1(y)).
\]
In \eqref{calc:127d} both \(r_d^2\) and \(N_{RH/H}r_d\)
approximate \(d\) to relative order \(\Gamma\). Thus
\(T_2(r_dy)-dT_2(y)\) has order at least
\(2Y_--k_d+2\Gamma\), with margin
\(I/2+\lambda-b_0/2>0\) after trace.
In \eqref{calc:148h} apply \eqref{calc:130b}
to \(T_1(r_dy)\) and, for \(q\ne0\), to \(T_1(y)\)
at \(q\). Their margins are at least
\(A/2-(B+b_0)/4>0\). The two norm terms have opposite
signs and give \(-G\). This gives the asserted formula with
\(Q_0(x)=\psi_F(-e_{2,D/F}(x))\psi_D(D_2x)\)
as before \eqref{calc:196a}.

Above \(Y_+\) the two trace arguments exceed \(I/2\)
and \(-A/2\), respectively, and \(2Y_+\ge m\).
The last phase is trivial there by
\(vG\ge-k_d/2-B\) and \(2A>3B\).
Hence \(\Psi\) has representative \(-D_2r_d\) on
that open ideal. At a displacement of order
\(m/2-\epsilon/4\) the two trace margins are at least
\(\sigma/2+(B-\epsilon)/4,\ \lambda/2+(B-\epsilon)/4\).
The margin for \(G\) is at least
\((M-3B+3\lambda)/4\). Thus in the overlap the trace
refinements vanish there, but at \(M=t=3B\) the last
phase must still be evaluated.

\proofstep{1}{One fourth-norm adjoint for both intervals}\hypertarget{proofstep:5261091}{}  Take \(0<B\le2\epsilon<I\), \(b_0=\max(B,\epsilon)\), and choose \(\zeta\) of trace one over \(D\), \(v\zeta=-B/4\). Indeed the last quadratic is totally ramified with trace
gain \(B/4\) in \eqref{calc:127a}. Its different exponent is
\(2B+1\), so the traces of \(\pp_E^{-2B}\) and
\(\pp_E^{1-2B}\) are \(\pp_D^0\) and \(\pp_D\),
respectively. A preimage of one in the first ideal has
exactly the required order.

In \eqref{calc:144b} one has \(vD_4=-A\). A larger order would
kill the norm phase on all units, whereas the residue norm
is the surjective fourth power. Thus \(vK=-4A\). By
\eqref{calc:144c}, for \(\rho_z=D_4 b_z\) we have
\[
 \psi_D(\rho_z x)=\psi_F(zN_Dx)\quad(4v x+v z>-I),
 \qquad v(N_D\rho_z-Kz)\ge -4A+v z+I .
\]
Indeed \(b_zx\) reaches the fourth-norm domain and
the error in \(N_Db_z\) has relative order at least \(I\).
Use \(\rho_0=0\).
 Put \(V=N_{E/H}\zeta,\ U=\bar V-V,\ s_V=\Tr_{H/F}V,\ p=\Tr_H d,\ p'=\Tr_H(dV)\), with \(N_D=N_{D/F}\). For the adjoints \(\rho_z=D_4 b_z\) set
\(\Xi=(1-\zeta)\rho_p+\rho_{p'}.\)
Then \(v\Xi=-A-k_d/4\), and throughout \(v y\ge Y_-\)
\begin{equation*}
\fitmath{.987\linewidth}{\psi_H(dN_{E/H}y)=\psi_E(\Xi y),\qquad
 N_{E/F}\Xi\equiv K^2 n_d U^2
                       \quad\text{to relative order }>2\epsilon .}
\end{equation*}
Write \(y=a+b'\zeta\), with \(a,b'\in D\) the unique coefficients in the valuation basis \((1,\zeta)\). Indeed, \(2B\) is odd and \(v\zeta=-B/4\notin v(D^\times)=\frac14\mathbf Z\), so the two terms have distinct valuation classes. Hence \(v a\ge Y_-\) and \(v b'\ge Y_-+B/4\). The exact trace is \(\Tr_{E/D}y=2a+b'\). Put \(n_\zeta=N_{E/D}\zeta\). Since \(\Tr_{E/D}\zeta=1\), the exact pairing identity is
\begin{equation}\label{eq:trace237}
 \Tr_{E/D}(\Xi y)=a\rho_p+b'\rho_{p'}
                   +2b'n_\zeta\rho_p+2a\rho_{p'} .
\end{equation}
We estimate the last two terms after taking the ground trace. The mixed fourth terms are killed after trace since
\begin{equation*}
\fitmath{.987\linewidth}{4Y_-=k_d-\epsilon-b_0,\qquad
   \min(I-B/2,W-B)>\epsilon+b_0-B .}
\end{equation*}
For \(B\ge\epsilon\) the right side is \(\epsilon\), and for \(B<\epsilon\) use \(2\epsilon<I\). The remaining terms have phase \(\psi_F(pN_Da+p'N_Db')\). Both adjoints apply since \(v p\ge-k_d+B,\ v p'\ge-k_d\) and \(\epsilon+b_0-B\le2\epsilon<I\). The extra pairings of \(2b'N_{E/D}\zeta\,\rho_p,\ 2a\rho_{p'}\) have orders after trace at least \(e-(\epsilon+b_0)/4>0\).

The relative norm is
\[
 N_{E/D}\Xi=n_\zeta\rho_p^2+\rho_p\rho_{p'}+\rho_{p'}^2 .
\]
All three orders are at least \(-2A-k_d/2\). The mixed
terms of their quartic norm gain \(I>2\epsilon\) by
\eqref{calc:139c}. Thus \(N_{E/F}\Xi/K^2\) agrees with
\(p^2N_HV+pp'+(p')^2\) modulo orders \(>-2k_d+2\epsilon\),
since \(N_D n_\zeta=N_HV\). Moreover
\[
 U=N_{E/H}(1-\zeta)-V
   =1-T_1(\zeta)+T_2(\zeta)-T_3(\zeta).
\]
The three minors have orders at least \(A-B,I-B,A-3B/2\).
Hence \(v(U-1),v(s_V-1)\ge I-B\), using \(v(2V)=e-B\).
Replacing \(pp'\) by \(-s_Vpp'\) gains \(I\) above
\(-2k_d\) since \(v p\ge-k_d+B\). The resulting sum is
\[
 (p'-pV)(p'-p\bar V)=-n_d U^2 .
\]
This proves the norm formula and the order of \(\Xi\),
as \(U\) is a unit and \(e>2\epsilon\). For \(B<I-\epsilon\)
we can suppress \(U^2\). In the overlap we retain it
as in \eqref{calc:218b}.

We verify the cancellation of \eqref{calc:218c} in the overlap
\(I-\epsilon\le B<2\epsilon\). Put
\[
 J_d=P(0)+n_d^2,\qquad L=K n_d/J_d,\qquad
 w=d_H(L),\quad s_H=d_H(1),\quad \delta=\Xi/z_E .
\]
Here \(d_H\) is the quadratic norm representative of
\eqref{calc:130b} for \(H/F\). Write \(\alpha\) for the
ordinary coefficient of \(\kappa_{H/F}\), so that
\(v\alpha=-2B\) and \(-N_Hs_H\) agrees with \(\alpha\)
to relative order \(B\) by \eqref{calc:130c}.
We have \(vL=-2\epsilon\). As in \eqref{calc:218c}, the phase of
\(z_DN_{E/D}\delta\) equals \(\psi_F(LU^2)\).
Indeed the argument has order \(-A-\epsilon/2\), so
division by \(D_4\) reaches \eqref{calc:144b}. This gives the
ground exponent \(N_Dz_D\,N_{E/F}\Xi/(K\,N_HP(-d))\).
In \(N_Dz_D\) the mixed terms gain \(I\) and the pure
norm of \(r_d\) uses precision \(2\Gamma\). In \(P(-d)\)
the intermediate terms gain \(I\) and \(d^4\) agrees
with \(n_d^2\) to relative order \(2B\). Thus \(N_Dz_D\)
and \(P(-d)\) agree with \(J_d\) to relative order
\(>2\epsilon\) since \(I,2\Gamma,2B>2\epsilon\).
For \(x=T_2(\zeta)-T_3(\zeta)\) one has
\(v x\ge I-B,\ v\Tr_H x\ge I\), the latter since
\(\Tr_H U=0\). As \(A-B>\epsilon\), squaring gives
\(U^2\equiv1+N_Hx\) through order \(2\epsilon\).
Thus the additional phase is \(\psi_H(wx)\) by
\eqref{calc:130b}, since \(I-B>\epsilon-B/2\).

Choose \(r_w\in RH\) by \eqref{calc:127d} and put
\(b_w=N_{E/D}r_w,\ y=T(r_w\zeta)\).
The substitution for \(wT_2(\zeta)\) has margin
\(2I-3B/2-\epsilon>0\), and \(v y\ge-(B+\epsilon)/2>-A/2\).
Using \(T_3(\zeta)=V T_1(1/\zeta)\) in \eqref{calc:148h} gives
\[
 \psi_H(wx)=\psi_D(D_2y+b_w n_\zeta)\,
       \psi_F(-N_HT_1(r_w\zeta))\,\psi_E(-wV/\zeta).
\]
Here \(b_w\) agrees with \(w\) to relative order \(B/2\)
by the square precision and the trace gain from \(RH\) to \(R\).
Also \(V^2\) and \(n_\zeta^4\) agree with \(N_{E/F}\zeta\)
to relative order at least \(B\), so \(V/n_\zeta^2\)
agrees with one to order \(B/2\). Thus replacing \(wV\)
by \(b_w n_\zeta^2\) in the last phase has margin
\(A-B-\epsilon>0\). Since \(T(n_\zeta^2/\zeta)=n_\zeta\),
this cancels the term \(b_w n_\zeta\).

For \(a\in RH\), \(T(a\zeta)-a=(\bar a-a)(1-\zeta)\)
has order at least \(v a+B/4\), where the bar fixes \(R\).
Thus \(N_D y\) agrees with \(w^2\), and hence with
\(\alpha L\), to relative order at least \(B\), by taking
fourth powers and using \eqref{calc:130b}--\eqref{calc:130c}.
The signs of these approximations do not affect the phase
since \(e>I>2\epsilon\).
Since \(v(D_2 y)\ge-A-(B-I+\epsilon)/2\) and
\(2(B-I+\epsilon)<B\), applying \eqref{calc:144b} after
division by \(D_4\) gives \(\psi_F(\alpha C_2 n_d/J_d)\).

There remain the trace norm and the phase of \(G\delta\).
Their bounds are
\[
 vT_1(r_w\zeta)\ge(k_d-3B+2\lambda)/2,\qquad
 v(G\delta)+W\ge(M-3B+3\lambda)/4 .
\]
Both phases vanish except possibly at \(M=t=3B\),
\(\lambda=0\), when \(q=0\). At this endpoint
\(3B+\epsilon=2A\) and \(J_d\sim n_d^2\), where
\(\sim\) denotes equality to positive relative precision.
For the first phase apply \eqref{calc:130b} at one. This gives
\(\psi_D(-y')\), where \(y'=T(s_H r_w\zeta)\).
The trace estimate just proved gives \(y'\sim s_Hr_w\)
and \(v y'=-A\). Consequently
\[
 N_Dy'/K\sim s_H^4 w^2/K\sim\alpha^3 L/K
        \sim\alpha^3/n_d .
\]
Applying \eqref{calc:144b} to \(y'/D_4\) gives the sign
\(\psi_F(\alpha^3/n_d)\).
For the other phase, \(G=-s_Hr_d\) and
\(v(s_Hr_d/z_E)=B/2=Y_-+\epsilon/4\),
so the fourth adjunction just proved gives
\[
 \psi_E(s_Hr_d\delta)
    =\psi_H\big(cT_4(s_Hr_d/z_E)\big)
    =\psi_H(\alpha^2/c)=\psi_F(\alpha^3/n_d).
\]
Indeed \(s_H^4\sim\alpha^2,\ T_4(r_d)\sim c^2\) and
\(P(-c)\sim c^4\), giving positive relative precision at
order \(-B\). For the last equality use \eqref{calc:130b}
at one on the unit \(\alpha^2/(s_H c)\).
The two ground arguments have order zero, so their signs
are immaterial and the two identical characters cancel.

\proofstep{2}{The centre and the smaller tests}\hypertarget{proofstep:5265030}{} 

In both parts put \(N_a=T_4(x_a)\) and
\(\mathcal X_d=(C_2 d^2+K d)/P(-d)\). Then
\begin{equation*}
\fitmath{.987\linewidth}{\begin{gathered}
 v(N_a-C_2d^2/P(-d))\ge4X+2\Gamma,\qquad
 v(Kd/P(-d))=2I-\epsilon+2\sigma,\\
 v(N_a-\mathcal X_d)\ge2I-\epsilon>M/2,\qquad
 4X+2I-\epsilon-M=2g+\lambda,\quad
 4X+2\Gamma+B-k_d=2(g+\lambda)+\epsilon.
 \end{gathered}}
\end{equation*}
These follow by \eqref{calc:127d}. Consequently the comparison of
the full fourth and displacement units in \eqref{calc:196f} uses
only the additive difference, giving precisely the first
phase of \eqref{calc:235c}. The cubic at the centre is its second
phase. For \(B>\epsilon\) both phases are one.
Indeed in \(Kd^2/P(-d)\), of order \(-2\epsilon\),
replace \(d^2,P(-d)\) by \(-n_d,J_d=P_0+n_d^2\)
at relative precision \(B\). The ground term gains
\(e\) and the traced error gains \(2B\).
For the cube, expand \(1/z_E^2\) in the strict gap.
Each product from \(D,RH\) gains \(f\) by tracing
the \(D\)-factor to \(R\), then \(I+B/2\) from \(RH\)
to \(F\). The margin is \((B-\epsilon)/2+\lambda\).

Suppose first \(B<I-\epsilon\). In \eqref{calc:196d} use
\(\Gamma,W-B>\epsilon+b_0-B\) and \(I>\epsilon+b_0\)
as in \eqref{calc:215a}. Thus the same trace-one construction
gives \(\Xi\) with \(N_{E/F}\Xi\equiv K^2 n_d\)
to relative order \(>2\epsilon\), since
\(I-B>\epsilon\). The two fourth adjoints have
\(4v y+v z\ge-\epsilon-b_0+B>-I\) in their
respective coordinates.

For \eqref{calc:196e}, \eqref{calc:196f} we have \(B,b_0<2I/3\) and
\begin{equation*}
\fitmath{.987\linewidth}{\begin{aligned}
  2Y_-+\Gamma-M/2&=3I/4+\sigma/2-(b_0+B)/2>0,\\
  4X+2Y_-+\Gamma-M&=3I/2-2\epsilon-(b_0+B)/2>0 .
 \end{aligned}}
\end{equation*}
The latter uses \(b_0<I-\epsilon\). The first trace
and the two substitutions have the margins of \eqref{calc:215a}
since \(I/2-3B/4,\ I/2+\lambda-b_0/2,\ A/2-3B/4-b_0/4\) are positive. At \(x_a\) the
second minor gains \(I\) above \(2X\), by expanding
\(D_2/z_E\) into products from \(D,H\) and using
\(2\Gamma>I\) in \eqref{calc:127d}. The other product bounds use
\(5X+W>M,\ 6X+I-M=2g+\lambda>0\) and \(4X>m\).
On the closed ideal \(3Y_-+W-M=m/2-(3b_0-B)/4>0\)
and \(4Y_->k_d/2\) by \(\epsilon+2b_0<2I\).
Thus \eqref{calc:196e}, \eqref{calc:196f} and the two translations apply.
Put \(\delta=\Xi/z_E\). The remaining factor is
\(1/\Psi_E^0(-\delta)\), with \(v\delta=m/2-\epsilon/4\).
For \(B\le\epsilon\) this is exactly \(Y_-\). In particular
the open cutoff above \(Y_+\) does not justify discarding
either refinement at \(-\delta\). We verify the identification
with the denominators of \eqref{calc:235b} on the closed ideal.

Write \(T=\Tr_{E/D}\), let \(m_i\) be the signed line
multiplicities and use \(\delta_i,r_i\) of \eqref{calc:235b}.
With \(u=I/2,\ h_i=-v z_i\), put
\[
 \begin{aligned}
 a_1&=(D_0-A)/2-\epsilon/4,&
 E_1&=T\delta-\sum_i m_i\delta_i,\\
 a_2&=-A/2-\epsilon/4,&
 E_2'&=T(r_d\delta)-\sum_i m_i r_i\delta_i .
 \end{aligned}
\]
Zero shifts give zero increments. For nonzero shifts
\(v\delta_i=-A-h_i/4+\max(D_0,h_i)\ge a_1\)
and \(v(r_i\delta_i)=v\delta_i-h_i/2\ge a_2\)
by \(|h_i-D_0|\ge g\).

Test the two differences against \(y\in D\) of order
\(\ge-A-a_\nu-\epsilon/2\) for \(\nu=1,2\), respectively.
The arguments \(y/z_E,r_d y/z_E\) have orders at least
\(v\delta+\sigma/2,v\delta+\lambda/2\), respectively,
so the fourth adjunction above applies even at equality.
On the scalar lines the fourfold orders of
\(y/(\beta+z_i),r_i y/(\beta+z_i)\), less \(h_i\),
are at least \(-u-\epsilon>-I\). The two pairings are
therefore the ground phases on \(N_D y\) times the respective
coefficient differences
\[
 \Tr_{H/F}\frac{d}{P(-d)}-\sum_i\frac{m_i z_i}{P(-z_i)},
 \qquad
 \Tr_{H/F}\frac{d\,N_{E/H}r_d}{P(-d)}
     -\sum_i\frac{m_i z_i N_Dr_i}{P(-z_i)} .
\]
The norm substitutions in the second difference gain
\(2\Gamma>I\) and at least \(I\), respectively, on terms
already of order \(>D_0\) by the strict gap.
By the first derivative projections above the two differences
have orders \(>3D_0+I,>D_0+I\). The losses on \(N_D y\)
are at most \(3D_0+u+\epsilon,D_0+u+\epsilon\).
Thus the margin is at least \(I-u-\epsilon=g>0\).
Since the testing ideals are closed, raw duality gives
\[
 v E_1>a_1+\epsilon/2,\qquad v E_2'>a_2+\epsilon/2 .
\]
Indeed the annihilator of grade \(\lceil4(-A-a_\nu-\epsilon/2)\rceil\)
starts at \(1+\lfloor4(a_\nu+\epsilon/2)\rfloor\).
These errors are above the respective midpoints and their
polars against the sums have strictly positive margin by
\(2a_1+\epsilon/2=D_0-A,\ 2a_2+\epsilon/2=-A\).

For the sign put \(B_{ih}=\psi_D((\beta+r_i r_h)\delta_i\delta_h)\).
The trace product in the second polar dies by \(a_2+A>0\).
The full polar product, including repeated lines, is
\[
 \mathcal B=\prod_{i<h}B_{ih}^{m_i m_h}
               \prod_i B_{ii}^{\binom{m_i}{2}}
  =\psi_F\left(K\,\frac{J_d n_d}{N_H P(-d)}\right)
  =\psi_D(z_D N_{E/D}\delta).
\]
The first equality after the product is \eqref{calc:196b}
with the second divided derivative computed through weight
\(I\) as above. The last uses
\(N_D z_D\equiv J_d,\ N_{E/F}\Xi\equiv K^2 n_d\)
to relative order \(>2\epsilon\), by \(I,2\Gamma>2\epsilon\)
and \(I-B>\epsilon\). The argument of the norm conversion
has order \(-A-\epsilon/2\) and the ground deficit is \(2\epsilon\).
By the quadratic product law for integer multiplicities,
\[
 \prod_i\bigl[Q_\theta^0(-\delta_i)Q_0(-r_i\delta_i)\bigr]^{m_i}
  =\frac{Q_\theta^0(-T\delta)Q_0(-T(r_d\delta))}{\mathcal B}
  =\Psi_E^0(-\delta).
\]
This proves the needed reciprocal identity with the actual
offsets. The centre calculation above supplies the numerators.

In particular when the scalar dominates, the repeated line
at \(q\) in the reference has diagonal polar
\(\psi_F(Kq^2/P(-q))\), by the single pair in
\eqref{calc:196b}. Both refinements at the doubled arguments
are one by \(e>I\). The two numerator phases of
\eqref{calc:235b} square to one, with respective margins at least
\(e-2\epsilon,\ e-\epsilon/2\) after doubling.
Consequently
\[
 \mathcal R(q)^2=\psi_F(Kq^2/P(-q))
               =\psi_F(-Kq^2/(P_0+q^4)).
\]
Here the denominator change gains \(>I\) and the sign change
costs \(e>2\epsilon\). This is precisely the squared endpoint
in the divisor of \eqref{calc:170a}; it cancels against the
actual reference with the two scalar displacements retained
as after \eqref{calc:196h}.

The constant projection vanishes in the character by
\(2I-2\epsilon>2B\). The compact unit has order at least
\(M-2B>I\), so \eqref{calc:228b} is ordinary and the scalar norm
has only its trace by \(M+I>4B\). The test reductions
\eqref{calc:154a}, \eqref{calc:170b} use \(A>B,\ D_0>3B\). This proves the assertion in the smaller range by the normalized comparison \eqref{calc:170a}.

\proofstep{3}{Overlap for \(I-\epsilon\le B<2\epsilon\)}\hypertarget{proofstep:5268019}{} 

Let \(I-\epsilon\le B<2\epsilon\). Thus \(b_0=B>\epsilon\)
and \(b=B-I+\epsilon\ge0,\ 2b<B\).
The proof of \eqref{calc:218b}, \eqref{calc:218c} applies without change.
In detail the trace-one construction now retains \(U^2\)
since \(I-B\) need not exceed \(\epsilon\). Its two
fourth adjoints only need \(4v y+v z\ge-\epsilon\).
For the correction \(U^2\) the inequalities are
\begin{equation*}
\fitmath{.987\linewidth}{I-B>\epsilon-B/2,\quad 2I-3B/2-\epsilon>0,\quad
 B+\epsilon<A,\qquad A-3B/2\ge\epsilon/2+\lambda .}
\end{equation*}
They give the two adjunctions and cancellation in \eqref{calc:218c},
including the two identical signs at \(M=t=3B\).

For \(q=0\) use \eqref{calc:218d} and its translations. The
test-minor substitution has margin \(I/2+\lambda-B/2\),
the fourth term is ordinary by
\(8X+B-t=2(g+\lambda)+B-\epsilon>0\), and the
cube on the ideal has margin \((m-B)/2>0\).
Thus the extra phase is \eqref{calc:218e}. On the compact side
the increment of order at least \(P'=M-2B\ge M/3>I/2\)
reaches \eqref{calc:228b}. Its even coefficients have weights
\(\ge P'+B>I\) by the odd fraction argument of Proposition~\ref{calc:218},
so the discrepancy vanishes. The constant projection
has the even term \(\psi_F(\alpha C_2 n_d/J_d)\)
since \(2b<B\), and the odd term gains \(B\) on projection.
Combining with \eqref{calc:235a} gives precisely \eqref{calc:218e}.

For \(q\ne0\) we have \(M=h>3B,\ \lambda=0\).
Apply \eqref{calc:220a}--\eqref{calc:220e}, including both additional
representatives. For clarity, the margins for the two
norm terms in \eqref{calc:148h} at \(w_q\) are
\((M-3B)/2,\ M/2+A-3B>0\), and the substitution
in \eqref{calc:220b} uses \(I/2-B/2>0\). In the full unit
calculation \(6X+I-M=2g>0,\ 4X>2\epsilon\).
At \(\delta'\) the trace margins use \(B>\epsilon\)
and \(M>3B\). In \eqref{calc:220d} the mixed gain before the
outer norm is \(I/2-B/4>\epsilon/2\), and the required
norm precision follows from \(I,2B>2\epsilon\).
This gives \eqref{calc:220e}.

We use \eqref{calc:235a} and the same even projection for its first
factor. For its second factor put
\(\rho=\epsilon-2(I-B),\ P_1=M-2B=I-\rho>I/2\).
Thus \eqref{calc:228b} applies, with the quadratic coefficient
\(\alpha q/J_d\) to the required precision by
\(B>\epsilon\ge\rho\). The two adjunctions of \eqref{calc:219b}
are strict since \(2\rho<I\) and
\(-I/2-\rho/2>-A/2\). Here \eqref{calc:144d} gives the scaling
and \eqref{calc:145f} kills the constant term by \(P_1>I/2\).
Consequently \eqref{calc:219a} identifies the second factor
with the odd projection and the compact discrepancy.
The scalar norm at the differential contributes only
its trace by \(M+I>4B\).

Here the two projections are seen directly in the
scaled basis \(1,c^{-1}\). To relative precision \(B\)
the even displacement is \(-C_2 n_d/J_d\), and the
odd one \(K(q+c)/J_d\). The constant contribution
of \(c\) gains \(B\) by its quadratic equation.
The changes due to the old scaled inverse coefficient
also gain \(B\) by \eqref{calc:170b}. The deficits in the
\(\kappa\)-phase are at most \(2b,\rho\), both \(<B\),
so the odd projection is \(\psi_F(K\alpha q/J_d)\).
All these exponents allow a sign change.

In both orders \eqref{calc:154b}'s first bound uses \(A>B\)
and \(M\ge3B\), with the strict upper gap at
\(M=t=3B\) as in \eqref{calc:236a}. Equation \eqref{calc:170b} uses the
same trace gain.
At \(t>4B\) use the common test coefficient, since
then \(M-2B>I\) here. In all translated comparisons
retain the two endpoints at \(q\) as in \eqref{calc:235a}
and the cancellation following \eqref{calc:196h}. This proves
the normalized signed identities of \eqref{calc:170a}.

\proofstep{4}{Trace and norm estimates at the critical values}\hypertarget{proofstep:5272613}{}  For use in a common proof put \(u=I-f-V,\ \epsilon=u-g,\ m=M-A,\ b_0=\max(B,\epsilon)\) and \(X=(I-\epsilon)/2\). For \(B\le2\epsilon\) the same trace-one construction above proves \eqref{calc:196d} and \eqref{calc:218b} with \(I\) in place of the absolute ramification bound. Indeed the argument only uses \(f\ge I/2,\ I>2\epsilon,\ B<I\), the two adjoint domains, and the indicated trace and second-minor gains. The two norm contributions of \(d_1\) in the strict case must both be used as in \eqref{calc:214b}. On the smaller interval \(B<I-\epsilon\), \(b_0<I-\epsilon,\ b_0<2I/3\), and \(Y_- -X=(f-\lambda-b_0/2)/2\). This is positive for \(u<f\). At \(u=f=I/2\), \(B<2\epsilon\) by parity, so strictness persists. In \eqref{calc:196e} the trace to \(D\) of \(r_d y\) need not exceed the midpoint of \(Q_0\) on this entire ideal. Keep \(Q_0\) itself. By \eqref{calc:148h} the relative norm joins \(\beta N_{E/D}y\) and the remaining trace norm dies by \(A/2-3B/4-b_0/4>0\). On the open ideal above \(Y_+\) the trace arguments strictly exceed the midpoints. This is sufficient for the two translations.

The second test minor on the closed ideal exceeds \(M/2\) by at least \(I-(b_0+B+\epsilon+\lambda)/2>0\). Its product with the full fourth increment has margin \(2I-f-2\epsilon-(b_0+B)/2>I-f-\epsilon>0\) even before the last trace. The remaining margins in \eqref{calc:215a} are strict also at \(V=0,\ f=I/2\) since \(g>0\). For \eqref{calc:196g}, \(4v y\) on the two testing ideals is bounded below by \(-3D_0-u-\epsilon,-D_0-u-\epsilon\), respectively. Since \(u+\epsilon<2u\), the two projections of the first divided derivative suffice. The errors pair trivially by \(2a_1+\epsilon/2=D_0-A,\ 2a_2+\epsilon/2=-A\) with the strict errors of \eqref{calc:196g}. The second divided derivative gives the cross terms exactly as in the verification of \eqref{calc:235a}. For \(B\ge I-\epsilon\) retain \(U^2\), use \eqref{calc:218c} with its two endpoint characters as proved above and \eqref{calc:219a} for the possible odd coefficient. Thus the residual calculation is common to the strict, equal and critical cases. It uses their respective scalar lists, source refinements, true test coefficients, and the normalization \eqref{calc:170a}.

For \eqref{calc:236a} at \(M=D_0\) the centre improvement \(X'-X>0\) follows from \(\lambda>0,\ I>B\), so no use of an open source group at equality is necessary. At \(M=t=3I,\ B\le I\) in \eqref{calc:212d}, apply \eqref{calc:148d} by testing \(a/z_E\), of order at least \((M-B)/2>Y\), giving the strict trace even if \(\ell=0\). The three thresholds for the coefficient probe on \(v y\ge B/2\) in \eqref{calc:212e} differ from \(2B\) by \(3(I-B)/2,\ I-B,\ 0\) for degrees one, two and four. This explains exactly why all three terms are retained at \(B=I\), including their cancellation for \(2\ell<B/2\). For the smaller values of \(M\) with \(B>2\epsilon\) use the common argument following \eqref{calc:213g}.

It remains to combine the cases. Proposition~\ref{calcs:D5.17}
gives the scalar and unramified quadratic comparisons.
Proposition~\ref{calcs:D5.18} reduces the remaining tests to
\eqref{calc:234a}. Proposition~\ref{calcs:D5.20} applies under
\eqref{calc:236a}. In the complementary range \(M<3I\) and
\(B\le2\epsilon\), the preceding calculation gives the required
identities. This proves the assertion for all odd \(s>8e\).
In particular, when \(e=1\) it covers every odd \(s>7\),
independently of the residue field.
\end{proof}

\subsection{Intrinsic partitions and the signed comparison}

\begin{proposition}[Intrinsic partitions below the absolute bound]\label{calcs:D5.22}
For odd \(4e+3<s<8e\), the inducing-break bounds of
Proposition~\ref{calcs:D5.2}, the intrinsic partition of
\eqref{calc:223a}, and the single-projective-break
classification of Proposition~\ref{calcs:D5.5} remain valid.
The compact complement consists precisely of presentations
with all increments at least \(s/5\) and ordinary law at
grade \(\lfloor s/5\rfloor+1\). This is the partition
needed for the subsequent signed comparisons.
\end{proposition}
\begin{proof}
Let \(4e+3<s<8e\) be odd and \(s_*=s/5\).
The divisions Proposition~\ref{calcs:D5.2}, \eqref{calc:223a} as a partition, and Proposition~\ref{calcs:D5.5}
all persist. Two observations explain the removal of the
lower bound \(8e\).

\proofstep{1}{Arithmetic breaks}\hypertarget{proofstep:5276444}{} 

Every inducing field of an irreducible quartic of odd Swan
\(s\) has its last positive permutation break at most
\(s/4\). Indeed \(W_F^{s/4+}\) acts trivially on the
representation, hence fixes each inducing summand.
Consequently
\begin{equation}\label{calc:238a}
\fitmath{.86\linewidth}{i<s/4,\qquad a<s/4}
\end{equation}
for quadratic inductions and equidistant quartic inductions,
respectively. Equality is excluded by integrality of \(i,3a\)
and oddness of \(s\). Thus both \(s-4i\) and \(s-4a\) are
positive whenever used in Proposition~\ref{calcs:D5.2}. In its quadratic argument
\(2i<S<3i\) follows in exactly this way, and \(i<2e\).
All the other bounds there use \(5i>s\) or \(5a>s\)
and the projective identity \eqref{calc:129a}, together with
the rank-two bound preceding Proposition~\ref{calcs:D2.16}.
For a primitive relative block the descended character has
break \(s-4i\). For a quartic line without an intermediate
quadratic the new increment is \(s-4a\). Both are strictly
below \(s/5\) in their respective cases. This proves the
assertions of Proposition~\ref{calcs:D5.2} here. The strict relative
classification \eqref{calc:140a}--\eqref{calc:140e} uses \(s>5i\) or \(s>5a\)
and the comparison subgroup of \eqref{calc:223a}, so is unchanged.
In the complement \(s_*\) is still strictly below \(2e\),
and the argument of Proposition~\ref{calcs:D5.5} applies with that same closed
upper subgroup. In particular Proposition~\ref{calcs:D5.5} holds.

\proofstep{2}{Compact presentation and recovery}\hypertarget{proofstep:5277622}{} 

Write \(n=(s+1)/2,\ L=\lfloor s/5\rfloor+1\) and put
\begin{equation*}
\fitmath{.987\linewidth}{a_* = n-L,\qquad
        a_1=\min(\lfloor n/2\rfloor,\lfloor w/2\rfloor),
   \qquad a_2=\min(a_*,\lfloor w/2\rfloor).}
\end{equation*}
We use \eqref{calc:116a} as in \eqref{calc:140a}, stopping at \(a_*\) if it is
reached on the first step. The key inequalities are
\begin{equation}\label{calc:238b}
\fitmath{.86\linewidth}{\begin{gathered}
  n-L\le3e,\quad
  2L\ge\lceil n/2\rceil,\qquad
  n+\lfloor n/2\rfloor>2(n-L).
 \end{gathered}}
\end{equation}
They follow from \(s<8e,\ n=(s+1)/2,\ 5L>s\).
At the first change the effective shift is at most
\(\lfloor n/2\rfloor\), so the two trace errors of
\eqref{calc:116d} have positive order. The wild different stays
fixed below \(n\) and stays at least \(n\) otherwise.
For a second change recompute \(a_2\) with the resulting
different. Now \(a_1=\lfloor n/2\rfloor\) and \eqref{calc:238b}
gives \(2(n-a_2)\ge n-a_1,\ n+a_1>2a_*\).
In addition \(2(n-a_2)>s-w\). These are the conditions
for the two-step pairing of \eqref{calc:140h}, both for adapting
and comparing. The second change preserves the capped
different \(\min(w,2a_*)\).

In the final field of least increment \(u\) we can
therefore use the ordinary grade
\begin{equation}\label{calc:238c}
\fitmath{.86\linewidth}{n-\min(a_*,\lfloor3u/2\rfloor).}
\end{equation}
If \(u<s_*\), the minimum is \(\lfloor3u/2\rfloor\)
by rounding. If \(u\ge s_*\), it is \(a_*\).
For instance with \(s=5m+r,\ 0\le r<5\), the cap is
\((3m+r-1)/2\), and \(3u\) is integral. This gives
both assertions by comparing \(3u\) with \(3m+3r/5\).
If either of two adapted presentations has \(u<s_*\),
choose the smaller \(u\) and use \eqref{calc:140h} at its shift.
The excess exceeds \(4u\) by \(s>5u\), so the partition
and recovery in Proposition~\ref{calc:223} hold. On the complement we have
ordinary grade \(L\) and agreement to excess
\(2n-L=s-\lfloor s/5\rfloor\), exactly as in Proposition~\ref{calcs:D5.8}.
Conversely a presentation with increments \(\ge s_*\)
and ordinary law at \(L\) belongs to that complement.
This proves the compact partition.
\end{proof}

\begin{proposition}[The single-break correspondence in the intervening range]\label{calcs:D5.23}
Let \(s\) be odd with \(4e+3<s<8e\). There is a bijection
between the Weil classes with a single projective break
described in Proposition~\ref{calcs:D5.5} and the compact
classes complementary to \eqref{calc:223a}. It identifies
determinants with central characters and preserves the signed
local factors for all tests of ranks one and two, including all
scalar twists. The construction uses only the partition
\eqref{calc:238a} and is independent of the comparison of
signed factors on the other classes.
\end{proposition}
\begin{proof}
We explain how to adapt the arguments from
Proposition~\ref{calcs:D5.6} through Proposition~\ref{calcs:D5.21}.

\proofstep{1}{Compact twists and scalar orbits}\hypertarget{proofstep:5280819}{} 

In the integral scale \(s=5j\) we have \(j\ge3,\ j<2e\).
The estimates in Proposition~\ref{calcs:D5.6} and in the proofs
from Proposition~\ref{calcs:D5.9} through Proposition~\ref{calcs:D5.14}
use only these
inequalities, \(s=5j\), and \(4e>2j\). In particular
the three nontrivial coefficient excesses in Proposition~\ref{calcs:D5.6}
still have lower bounds \(3j,2j,3j\). The changes of
order \(3j\) and higher in Proposition~\ref{calcs:D5.9} and
Lemma~\ref{calcs:D5.10} are available
since \(3j\ge(5j+1)/2\), independently of \(e\).
The tame dilations of Corollary~\ref{calcs:D5.13} preserve \(s>4e+3\).

In Proposition~\ref{calcs:D5.8} replace \(n>4e\) by \(n>2B\) for the break
\(B\) of a prospective quadratic self-twist. Indeed a
twist of break \(B\ge s/4\) has strictly greater slope
since \(s\) is odd. For \(B<s/4\) the first determinant
term on the matrix group has ground grade at least
\(\lceil n/4\rceil>B/2\), and each higher one has
grade at least \(\lceil 2n/4\rceil>B\). This is precisely
the calculation of \eqref{calc:135c}. If \(B>j\) the comparison
ending at \(2B-j+1\) uses a shift between zero and
\(n-1-j\). We use \eqref{calc:238b} through the pairing step.
For \(B\le j\) the remaining estimates of \eqref{calc:226a}--\eqref{calc:226b}
use only \(4e>2j\). The exclusion of order four uses
\(e>j/2\). On the original scale of a nonintegral
break one uses the same comparison ending at
\(\lfloor2B-s/5\rfloor+1\) for \(B>s/5\) and the
cap of \eqref{calc:238b}. Thus the geometric self-twist group
and all the plane arguments are unchanged.

To avoid any dependence on the other classes for twist
invariance, in the integral case with a stable plane
first apply Proposition~\ref{calcs:D5.14} directly to the twisted induction.
The field is unchanged and the line has Swan \(2j\)
by the induction formula and preservation of the quartic
slope. Its compact class agrees with the lower translate
by the scalar-detection argument of Lemma~\ref{calcs:D5.12}, as applied in Proposition~\ref{calcs:D5.14}.
In odd unramified descent the lifted lower translate
therefore belongs to the compact complement. A ground
class in the other sector cannot have such a lift.
Indeed its adapted presentation stays ordinary on the
required subgroup by unramified norm. For the grade
\(m=n-\lfloor3u/2\rfloor\) we have
\(2m>s-3u\ge s-w\), and its increments are unchanged.
For the quintic step use the same observation with the
scaled grade \(m'=(5s+1)/2-\lfloor15u/2\rfloor\).
In original grades \(m'/5>(s-3u)/2\), so the trace
reaches \(m\) and the higher terms have order \(>s-w\).
The least increment scales by five. Conversely the
complement is preserved on lifting by Proposition~\ref{calcs:D5.8}, \eqref{calc:233a}.
This proves the necessary twist invariance in both
descents. Their character extensions, power identities
and signs use \eqref{calc:238b}--\eqref{calc:238c} for the compact polynomial
precision and otherwise have no lower bound \(8e\).
This proves the assertion with determinant, scalar
and unramified quadratic tests.

\proofstep{2}{Test break bounds after scalar comparison}\hypertarget{proofstep:5283756}{} 

The high scalar criterion of Lemma~\ref{calcs:D1.4} now
applies to the same minimum pair. In particular the signed
comparison holds for every quadratic test of actual
depth \(>3s/8\), including its translations of such
depth. This criterion is only used after all signed
scalar tests and the determinant have been matched.
Thus for a remaining odd-Swan core of depth \(t\)
one has \(t<3s/8\). Equality is impossible by the
half-integral depth lattice. Under each tame scaling of
\eqref{calc:234a} this strict inequality persists. Consequently
in the final tower, for half the least test break \(B\),
\begin{equation}\label{calc:239b}
\fitmath{.86\linewidth}{3B\le t<3D_0/2,\qquad
                   B<D_0/2=5I/4 .}
\end{equation}
These are the only upper bounds on \(B\) needed in
Lemma~\ref{calcs:D5.19} and Propositions~\ref{calcs:D5.20} and~\ref{calcs:D5.21}. In particular \(D_0>2B,\ A>B\) and
\(e>I\). In \eqref{calc:236a} replace the old \(B\le e<5I/4\)
by \eqref{calc:239b}. The upper scalar comparison for the second
minor still uses the scaled polynomial at \(-M\).
In Proposition~\ref{calcs:D5.21} the automatic parity is valid since \(B<I<e\);
the closed norm identities use \(I>2\epsilon\), and
the positive-increment estimates of \eqref{calc:235a} require
\(e>I\). All steps of the signed descent in \eqref{calc:234a}
use the already established scalar comparisons on
this same family. This proves the proposition.
\end{proof}

\begin{proposition}[Signed comparison on the open part of the partition]\label{calcs:D5.24}
For odd \(4e+3<s<8e\), the intrinsic open sectors of
\eqref{calc:223a}, as extended by \eqref{calc:238a},
admit the full two-sided comparison: the determinant,
all signed tests of ranks one and two, the inverse, and
every scalar translate are preserved.
\end{proposition}
\begin{proof}
Under \eqref{calc:238a} the entire conclusion of \eqref{calc:223a} holds, including
the determinant, signed tests of ranks one and two, inverse
and scalar translates. We record which quantitative hypotheses
of the comparison are needed.

\proofstep{1}{Scalar comparison for strict pairs}\hypertarget{proofstep:5285894}{} 

In a strict pair write \(i\) for the first break, \(l_N>i\)
for the relative compact break, and
\(n=(s+1)/2,\ m=n-i\). At \(s>6i\) use just the block
part \eqref{calc:137b}. The label Proposition~\ref{calc:130}, \eqref{calc:136a} assume
\(s>6i,\ l_N>i\), with the split at \(l_N=2i\).
The estimates for terms divisible by two use \(2e\ge i\), in particular
\(e+h>2i\) at the upper scalar heights \(h>s/4\).
For \eqref{calc:133c}--\eqref{calc:133e} and lower equivariance the bounds are
\begin{equation*}
\fitmath{.987\linewidth}{n+i>4i,\qquad m>2i,\qquad
  2(m-i)\ge m,\quad m-i+l_N\ge m .}
\end{equation*}
An enhanced presentation gives \eqref{calc:238c} by the last
change of \eqref{calc:143a}, of excess \(n+i>4i\). Conversely \eqref{calc:238c}
already gives enhancement here. Neither the exhaustion
in Proposition~\ref{calcs:D2.16} nor its bound on the different enters.

When \(5i<s<6i\) use \eqref{calc:141a}--\eqref{calc:143a} as in Proposition~\ref{calcs:D5.3}.
Here \(i<s-4i<2i,\ n\le3i,\ n-2i>i/2\) and
\(4e\ge2i\). These give \eqref{calc:143d}, \eqref{calc:143g}--\eqref{calc:143h} and
the two excesses \(s-2i>3i,\ n+\lfloor3i/2\rfloor>4i\)
for the iteration, using \eqref{calc:238c} at its start.

For equal increments \(a\) use \(a<s/5<2e\).
The derivative argument of \eqref{calc:144a} makes \(w=3a\) odd
by \(4e>2a\). If \(s\le6a+1\), then \(2w\ge s-1>4e+2\)
gives \(a>1\), as needed in \eqref{calc:145j}, \eqref{calc:146e}.
Thus \eqref{calc:144a}--\eqref{calc:146a} apply with \eqref{calc:238c}. Otherwise
\(4\lceil w/2\rceil=2w+2<s\), so apply Proposition~\ref{calc:131a},
including \eqref{calc:112a} for \(w=1\). As in Proposition~\ref{calcs:D5.4}, \eqref{calc:140e}
uses the common subgroup \(W_F^{s/5}\), since
\(a<s/5<(s-a)/4\). This proves the inverse on the two
sectors with the determinant and all signed scalar and
unramified quadratic tests. Lower scalar equivariance
identifies the entire scalar orbits.

\proofstep{2}{An intrinsic bound on the test break}\hypertarget{proofstep:5287862}{} 

Transfer any source translate to the test first.
By the general upper quadratic comparison in
Lemma~\ref{calcs:D1.4},
the just-proved scalar profile for heights \(h>3s/8\)
identifies \(A_Y\) with the compact second coefficient
modulo \(\pp_F^{-\lfloor3s/8\rfloor}\), by varying
the ordinary linearizers. Thus all tests of depth
\(>3s/8\) are settled, with signs. Equality is impossible
by oddness. For the remaining odd cores and their
translates apply \eqref{calc:149a} and Propositions~\ref{calcs:D3.50} and~\ref{calcs:D4.1}. The actual depth
bound on the test persists under the scalar moves
and odd tame scaling. The scalar constructions above
work in each new scale. In particular \eqref{calc:182a} uses an
arbitrary odd-Swan quadratic, \eqref{calc:189c} uses \(i\le2e\)
or \(a<2e\), \eqref{calc:189d} uses \(m'>i'\), and at \(s=6a+1\)
both equidistant displacements have excess \(>s/2\).
Thus \eqref{calc:189e} and descent of both normalized references
apply with their signs.

In the final scale of \eqref{calc:189f} put \(D_0=s/4\),
\(k=\max(D_0,h),\ M=\max(k,t)\) as in the proof of Corollary~\ref{calcs:D5.1},
with \(h=0\) when the scalar is absent.
For the least test break \(j=2B\) and core depth
\(t=b/2\) we now have
\(3B\le t<3D_0/2,\qquad B<D_0/2<e .\)
This supplies exactly the smaller-depth bound \(D_0>2B\)
in Proposition~\ref{calc:223}. In particular \(j\) is odd. In the upper order
\(k=D_0<t\) with \(A>B\) the use of \eqref{calc:154a} does not require
\(k>3B\). With \(r=t-2B,\ \delta=t-k\) its estimates
use \(r+3\delta+B>2B,\ 2r+\delta>t-B\), including
\(t=3B\), and \eqref{calc:170b} uses \(\delta+B>B\).

\proofstep{3}{Numerical bounds for strict pairs and equal increments}\hypertarget{proofstep:5289572}{} We check the remaining numerical inequalities in Propositions~\ref{calcs:D5.3} and~\ref{calcs:D5.4}. 

For strict pairs put \(I=i/2,\ C=l/4\) for the least
arithmetic relative break \(l\), \(A=I+C,\ F_*=C+I/2\).
As in Proposition~\ref{calcs:D5.3} we have
\(D_0>5I/2,\qquad I/2<C\le(D_0-I)/3<e .\)
Thus \(l\) is odd, \(C\ne I,\ A\ne B\). At \(D_0>4C+I\)
use Proposition~\ref{calcs:D4.16} as in Proposition~\ref{calcs:D5.3}, since \(D_0>3I,3F_*\),
\(D_0-2A>2C-I\ge1/2\) and \(D_0>2B\).
Both \(D_0=4C+I\) and \(D_0=3I\) are impossible by parity.
For \(D_0<4C+I\) use the division of Proposition~\ref{calcs:D5.3}.

\noindent\(\bullet\)\enspace At \(D_0>3I\), \eqref{calc:207a} uses only
  \(D_0>3\max(I,C),\ e\ge\max(I,C,B)\).
  Below \(F_*\), \(A>B\) allows us to apply Propositions~\ref{calcs:D4.18},
  \ref{calcs:D4.28} or~\ref{calcs:D4.31}, using \(4B-D_0<I\) for \(B\le I\).
  Above \(F_*\) use \eqref{calc:208a} with \(D_0>2B\).
  In the row \(C<I,\ A<B\) of Proposition~\ref{calcs:D5.3},
  \(M\ge3B,\ P=M-2B\ge B>A>2C\) kill both terms
  of \eqref{calc:202b}, and the endpoint gain
  \(B-F_*-(B-A)=I/2\) is strict. This row requires
  neither \(A>e\) nor \(A>B\).

\noindent\(\bullet\)\enspace At \(D_0<3I\), \(A>3I/2>D_0/2>B\) directly.
  Also \(I/2<C<2I/3\). These are the bounds for
  the two trace changes of \eqref{calc:208b}, its negative
  \(d_0\) row and Proposition~\ref{calcs:D4.32}. At \(B\le I\) use \eqref{calc:214a}--\eqref{calc:220a}
  as in the proof of Corollary~\ref{calcs:D5.1} since \(V=D_0-I-3C\ge0\) and
  \(0<u=I-C-V<I/2<C\).

\noindent\(\bullet\)\enspace At \(B=F_*\) in either range \eqref{calc:210a} uses \(B>I,\ A>B\)
  and \(M\ge3B>2A\), with \(M+e>4B\).
  The fourth norm at \(M=3B\) is included by \eqref{calc:210b}.

For equal increments put \(I=a/2\). We use Corollary~\ref{calcs:D4.8}
at \(D_0>3I\), with \(D_0>2B\) and the additional
tame cubic at \(s=6a+1\). Otherwise \(5I/2<D_0<3I\).
For \(M<3I\), \(B<I<e\) allows us to apply the argument
for equal increments in the proof of Corollary~\ref{calcs:D5.1}. For \(M\ge3I\), use \eqref{calc:212a} with the two
changes of Proposition~\ref{calcs:D5.4}. Indeed \(B<D_0/2<3I/2=A\), and
when a scalar dominates the two polynomial excesses at
scale \(-M\) are at least \(2M-4I,3M-6I\), both
strictly greater than \(4B-M\) since \(M\ge3I,\ M>3B\).
This proves the signed comparisons by the same descent.
\end{proof}

\subsection{Direct comparison at low odd Swan conductor}

\begin{lemma}[Direct comparison above the quadratic test cutoff]\label{calcs:D5.25}
Let the odd quartic source have Swan \(s\) and depth
\(d=s/4\). Let the ramified odd-Swan quadratic core be
induced from a quadratic field of least break \(J\).
Write \(t_0\) for the core depth and \(t\) for its depth
after scalar translation. If
\[
 t+J/2>2d,
\]
then the arithmetic and compact determinant-relative factors
are both one, so the signed comparison follows from the
matched standard factors. In particular this treats every
\(J>d\). The remaining joint range is
\(3B\le t_0\le t\le2d-B\), \(B=J/2<d/2\),
including the boundary \(t+B=2d\).
\end{lemma}
\begin{proof}
\proofstep{1}{Test breaks above the source depth}\hypertarget{proofstep:5292442}{}  Put \(d=s/4\). The needed restriction in the signed computations is \(2B<d\), where \(2B\) is the least inducing break of the quadratic core on the comparison field. In fact one can prove the comparison directly for \(2B>d\) without computing \(A_Y\) or its restriction to a biquadratic field. This argument only uses local determinant-relative stability, rank-two correspondence and the preceding compact integrals. The compact test field need not be the arithmetic inducing field.

Write \(t_0\) for the depth of the ramified scalar-minimal core, \(t\) for its actual depth after scalar translation, and assume it is induced from a quadratic extension \(M\) of least break \(J>d\). Work first over the field of induction. The least-break bound gives \(t\ge t_0\ge3J/2\). The inducing character \(\nu\) after translation has Swan \(2t-J>2d\) and \(\omega_\tau=\kappa_{M/F}\nu|_{F^\times}\), whence
\begin{equation*}
\fitmath{.987\linewidth}{\Sw\omega_\tau\le\max(J,\lfloor t-J/2\rfloor)
                            \le t-J/2 .}
\end{equation*}
Writing \(W=Y-3-\det Y\), restriction to \(M\) has all breaks \(\le d\) by the Herbrand function below \(J\). Thus \(w(W\otimes T)=w_M(W_M\nu)=1\) by induction in dimension zero and strict high-character stability, since \(\det W=1\).

For a compact test coefficient \(C\) in its quadratic type put \(u=\Tr(C^{-1}),\ v=N(C)^{-1}\), and \(S=\Tr_D\beta,\ \omega=\omega_\Pi\). The trace of \(C\) linearizes \(\omega_\tau\) on ground grades \(>t/2\) by the ordinary type law, also after scalar translation. Hence
\(v_F u\ge t+J/2>2d,\qquad v_F v=2t>3d .\)
Here \(J\le t\) controls the ambiguity of a linearizer. The same inequalities apply if induction is achieved only after a tame extension of odd degree: divide its \(J\) by the ramification index for the ground inequalities. Indeed determinant Swan scales under tame restriction. For that descent \cite[4.9]{DeligneHenniart} applied to \(W\) and the rank-zero tame permutation difference against \(T\) gives the extension-degree power of the relative constant. It is two-primary by 4.2 because the determinant is one, so the equality to one descends. Alternatively one can perform the calculation entirely on the comparison field of \eqref{calc:189f} or \eqref{calc:234a} and use its signed descent.

Here are the signs on the compact side. For a ramified core with \(t>d\) the standard quotient is
\begin{equation*}
\fitmath{.987\linewidth}{\frac{w(\tau\omega)}{w(\tau)}
  =\frac{\psi_F(2S)}
       {\vartheta(1+S/C)\,\omega(N(C+S))}.}
\end{equation*}
At minimal depth this follows from the two odd rank-two Godement--Jacquet shells at \(C,C+S\), since \(S\) is ordinary for \(\omega\) on ground grades \(>d/2\). If \(t=h>t_0\) is scalar-dominant, write \(C=C_0+c_\chi\). The rank-two version of the high scalar shell above uses matrix grades \(h+1,h\), and gives
\begin{equation*}
\fitmath{.987\linewidth}{w(\tau_0\chi)=
 w(\chi)^2\psi_F(\Tr C_0)/
     \{\vartheta_0(C)\chi(N(C)/c_\chi^2)\}.}
\end{equation*}
Divide the same identity for \(\chi\omega\) by this one. The Tate quotient is \(\psi_F(S)/[\chi(1+S/c_\chi)\omega(c_\chi+S)]\); the middle sums agree, also for even \(h\), since the residual grade \(\lceil h/2\rceil\) exceeds \(d/2\). Cancellation gives the standard quotient displayed above.

The common compact integral gives \(w(\Pi\times\tau)/w(\tau)^4\) as in \eqref{eq:short-high}, also at a ramified minimum by dividing the formula there by the fourth power of the standard shell. Its source denominator is \(\Lambda(N(C)(1+u\beta+v\beta^2))\). Since \(v_F u>2d,\ v_Fv>3d\), the two increments have order \(>d\), so this value is \(\omega(N(C))=\omega(N(C+S))\). The remaining quotient of test arguments is
\begin{equation*}
\fitmath{.987\linewidth}{\frac{1+S/C+e_2(\beta)/C^2+e_3(\beta)/C^3+e_4(\beta)/C^4}
      {1+S/C}.}
\end{equation*}
Its increment has ground-normalized order \(\ge2(t-d)>t/2\). The label is ordinary there, including the determinant twist, since the quadratic norm error has order \(>t\). After multiplication by \(C\) the only possible term is \(e_2(\beta)/C\), since \(2t-3d>0\). Its trace \(e_2(\beta)u\) has positive valuation. Thus the relative factor is one, including its absolute sign. Determinants identify the two omitted standard quotients.

\proofstep{2}{Direct comparison for \(t+J/2>2d\)}\hypertarget{proofstep:5296878}{}  The calculation just given works under the single strict inequality \(t+J/2>2d\), including \(J<d\). Indeed \(t\ge3J/2\) implies \(t>3d/2\) under this hypothesis. For \(J<d\) the largest possible break of \(W_M\) is \(2d-J\), and
\((2t-J)-2(2d-J)=2(t+J/2-2d)>0 .\)
All compact bounds above use exactly \(t>3d/2,\ t+J/2>2d\). In particular after moving the scalar onto the quadratic test the only region still needing the joint calculations is
\(3B\le t_0\le t\le2d-B,\qquad B=J/2<d/2 .\)
Here equality \(B=d/2\) would require \(J=d\), excluded even after odd tame scaling. The endpoint \(t+B=2d\) has not been discarded.

If \(s<8e\), then \(B<d/2<e\), in particular \(B<5I/4\)
when \(d=5I/2\). If \(s>8e\), then \(J\le2e<d\).
\end{proof}

\paragraph{Numerical bounds for the lower range.}\hypertarget{proofstep:5298036}{}
We record the bounds used in extending the calculations of
Propositions~\ref{calcs:D5.3} and~\ref{calcs:D5.4} and
the arguments from Lemma~\ref{calcs:D5.19} through
Proposition~\ref{calcs:D5.23} to the lower range.
In Proposition~\ref{calcs:D5.3} for \(D_0>3I,\ B>F_*\), use the two different transports of \eqref{calc:208a}. The estimates \(D_0>4C,\ 3F_*>4C\) for the external list are for \(C<I\) only. They follow from \(D_0\ge I+3C,\ F_*=C+I/2\). If \(C>I\) one must instead retain \eqref{calc:191h} with \(4C-D_0\le C-I\). The required inequalities there are \(M+B>4F_*,\ M+2B>5C+2I\), both consequences of \(M\ge3B,\ B>F_*\). These estimates replace the stronger restriction \(D_0>3F_*\). For \(M>3B,\ A<B,\ C<I\), the bound \((4B-M-I)/2<B-F_*\) uses \(B>A>2C\). When \(D_0<3I\), use \(I/2<C<2I/3,\ 2A>D_0,\ A>B\) as in Proposition~\ref{calcs:D5.23}, with no assertion \(I>2e/3\) for the new range.

At \(D_0=5I/2\) one has \(B<5I/4,\ I<e\). In \eqref{calc:236a} for \(M\ge3I\) and a dominating scalar, both scaled excesses \(2M-4I,3M-6I\) are at least \(2M/3\), while \(4B-M<M/3\). When \(M<3I\), \(B<I\), and \(B>2\epsilon\), write \(v_0=3I-M,\ a_0=I-B\). The two strict bounds in the cube margin follow from \(\epsilon=v_0-\lambda,\ v_0\le I/2\). Indeed if \(\lambda\le a_0/2\), then \(B/2-v_0+3\lambda>2\lambda\). Otherwise it equals \(I/2+a_0-v_0>0\) with \(3a_0/2\) in place of \(3\lambda\). For Proposition~\ref{calcs:D5.21}, \(2\epsilon\) is integral while \(2B<2e\) is odd. Thus the remaining case has \(B<2\epsilon<I\). In its overlap \(I-\epsilon\le B\), the possibly closed equality \(A-3B/2=\epsilon/2+\lambda\) is exactly \(k_d=3B\), since the difference is \((k_d-3B)/2\). In the complementary interval \(B<I-\epsilon\), \(b_0=\max(B,\epsilon)<2I/3\) and \(b_0<I-\epsilon\). These imply both positive margins for \eqref{calc:196e}, \eqref{calc:196f} and \(3b_0-B<2I\), including \(\epsilon\) near \(I/2\). These inequalities and the division at \(M=3I\) use no upper bound \(t<3D_0/2\). The unit, adjunction and integral identities are used on the domains checked above.

\begin{proposition}[Direct mixed-characteristic comparison at low odd Swan]\label{calcs:D5.26}\label{calc:255xz}
At an enlarged tame scale with odd \(15\le s<8e\), the
three parts of the partition in \eqref{calc:238a} and
\eqref{calc:223a} give a bijection at minimum Swan \(s\).
It matches determinants with centres and preserves all signed
tests of ranks one and two, including scalar translates, with
the labels of Lemma~\ref{calcs:D1.1}.
\end{proposition}
\begin{proof}
Propositions~\ref{calcs:D5.22}--\ref{calcs:D5.24} were stated
for \(4e+3<s<8e\). Tame scaling preserves \(s/e\), so we
check directly which bounds in their proofs suffice at the
present scale. We use neither descent to the original field nor
an equal-characteristic rank-four comparison.

\noindent\(\bullet\)\enspace The arithmetic argument of
Proposition~\ref{calcs:D5.22} uses only the upper bound here.
The last permutation break is at most \(s/4\), and integrality
of \(i,3a\) makes \eqref{calc:238a} strict. Thus \(5i>s\)
gives \(2i<s-2i<3i\), while \(i<s/4<2e\) and \(s/5<2e\)
give the bounds for the quadratic characters in \eqref{calc:224b}.
The same closed group at \(s/5\) separates the cases in
Proposition~\ref{calc:223} and Proposition~\ref{calcs:D5.5}.

\noindent\(\bullet\)\enspace Write $s=5b+r$, $0\le r<5$,
$n=(s+1)/2$, $L=b+1$. Then
\[
 a_*=n-L=(3b+r-1)/2<3s/10+1/2<3e+1/2,\qquad
 2L>2s/5>(s+3)/4\ge\lceil n/2\rceil .
\]
Thus $n+\lfloor n/2\rfloor>2a_*$. Capping the shifts of
\eqref{calc:238b} by half the current wild different
gives the minimum in \eqref{calc:238c} and the
precision of \eqref{calc:140h}. For $5u<s$ the
integrality of $3u$ gives
$2(n+\lfloor3u/2\rfloor)\ge s+3u>8u$.
On the complement $2n-L=s-b\ge4s/5$, with equality for $r=0$.
Here we use only the weak comparison.

\noindent\(\bullet\)\enspace When $s=5j$, $j\ge3$ is odd and
$j<2e$. For a nonintegral break the quintic step gives $j'=s$
and $e'=5e$. These are the bounds used in Proposition~\ref{calcs:D5.23}
to apply the construction of Proposition~\ref{calcs:D5.6}
and the tame descent of Proposition~\ref{calcs:D5.17}.
Excluding an excessive quadratic twist uses $B<s/4$ and $n>2B$.
For $B>j$ in Proposition~\ref{calcs:D5.8}, write the four
conjugates as $x+x_i$ with relative grades at least $j$. Then
\[
 e_2=6x^2+3x(\Tr x-4x)+\sum_{i<k}x_i x_k .
\]
The different gives trace gain $3j$ and $4e>2j$, hence the
required gain $2j$ even when $n\le4e$. For $x\ne0$ use
$e_3(x)=N_{D/F}(x)\Tr_{D/F}(x^{-1})$, which gives the
full gain $w\ge3j$. In particular if $\partial x>2B-j$
and $B>j$, the third minor has grade $>6B$.

\noindent\(\bullet\)\enspace For strict pairs the estimates of
Proposition~\ref{calcs:D2.21} apply on both sides of $6i$.
Indeed $5i<s<8e$ gives $4e>2i$, and for $s<6i$ we have
$i<s-4i<2i$ and $n\le3i$.
For equal increments use Proposition~\ref{calcs:D2.25} throughout.
Indeed $5a<s<8e$ implies $4e>2a$, and if $s\le6a+1$ then
$6a\ge s-1\ge14$ gives $a>1$. This is the only use of
$s-1>4e+2$ in that scalar argument.

\noindent\(\bullet\)\enspace The scalar comparisons now identify the high
coefficient in Lemma~\ref{calcs:D1.4}, as in
Proposition~\ref{calcs:D5.24}. This treats quadratic depths
\(t>3s/8\). Equality is impossible since \(2t\) is integral
and \(s\) is odd. In what remains, the least inducing break \(2B\) of the quadratic core satisfies \(3B\le t<3s/8\) after the scalar moves and tame scalings of the proof of Proposition~\ref{calcs:D3.50}. With \(D_0=s/4\) this gives \(B<D_0/2<e\). For the strict pair \(I=i/2,\ C=l/4\) one has \(I/2<C\le(D_0-I)/3<e\); at equal increments \(I=a/2<e\). At the single projective break \(I=j/2<e\) and \(B<5I/4\). Thus all the comparisons of \eqref{calc:239b} and the bounds above for Proposition~\ref{calcs:D5.4} have precisely the same inequalities, including the strict inequality \(A>B\) deduced from \(A\ge3I/2>D_0/2\) when \(D_0<3I\). All subsidiary tame extensions retain \(s<8e,\ s\ge15\). The argument uses the stated local coefficient criterion and the rank-two transport in Proposition~\ref{prop:tamelabel}, independently of the bounded transfer later in the same discussion of high coefficients.

Thus the proofs of Propositions~\ref{calcs:D5.23} and
\ref{calcs:D5.24} apply on complementary parts of the partition
at this scale. The auxiliary tame changes inside these calculations
are separate from the Galois tower used for descent below.
\end{proof}

\section{Odd descent and separation by scalar twists}\label{app:D6}\runningguide{Part \thepart\quad\S\thesection\qquad Odd descent and separation by scalar twists}

We carry out the descent in a single Galois extension of odd
ramification index and odd residue degree. We prove compatibility with unramified quadratic restriction separately, since its degree is even. In the scalar separation argument below, the hypotheses on the residue cardinality and on the level are essential.

\subsection{Descent of the correspondence along the odd tower}

We first descend the correspondence and the identities for gamma
factors. The passage to the individual signed comparisons in
Theorem~\ref{thm:modd} is made in \S\ref{finish:thm:modd}.

\begin{proposition}[Independence of the tame tower at odd minimum Swan conductor]\label{calcs:D6.1}
Let \(F\) be a finite extension of \(\mathbf Q_2\) and \(s\) a
positive odd integer. There is a bijection between the isomorphism
classes of irreducible four-dimensional representations of \(W_F\)
of minimum Swan conductor \(s\) and those of supercuspidal
representations of \(\GL_4(F)\) of the same minimum Swan conductor.
This bijection is independent of the auxiliary tame tower.

Let \(Y\) correspond to \(\Pi\), and let \(\tau\) be the local
correspondent of an irreducible representation \(T\) of \(W_F\)
of dimension one or two. Then
\begin{equation}\label{calc:240a}
 \det Y=\omega_\Pi,\qquad
 \gamma(Y\otimes T,\psi_F)=\gamma(\Pi\times\tau,\psi_F).
\end{equation}
Both sides use the same normalization of the local variable.
The identities hold for every scalar twist of the pair \((Y,\Pi)\).
\end{proposition}
\begin{proof}
\proofstep{1}{Odd tame descent for minimal odd quartics}\hypertarget{proofstep:5306783}{}
Choose \(K=F_f(\varpi^{1/r})\) as in Lemma~\ref{lem:odd-large-tower},
with \(rs\ge15\), and put \(M=fr\). Then \((M,2(q^2-1))=1\).
Use the trace additive character over \(K\). The pair
\((s,e)\) becomes \((rs,re)\), so the direct comparison over
\(K\) is Proposition~\ref{calcs:D5.21} if \(s>8e\) and
Proposition~\ref{calcs:D5.26} if \(s<8e\).
There is no equality case. Fix a ground character \(\omega\)
as determinant or centre and prescribe \(\omega\circ N_{K/F}\)
upstairs.

On the Weil side use restriction. The inertia constituents
form one Frobenius orbit with multiplicity one, since the quotient
by inertia is cyclic. Each extends to its stabilizer, the Weil group of
an unramified extension. Their Swan conductors are equal integers,
so the orbit length divides both \(4\) and \(s\). It is one.
Restriction from inertia to wild inertia again has multiplicity
one by cyclicity of the finite tame quotient, and the orbit length
is odd and divides four. Thus wild inertia acts irreducibly,
also after tame restriction. An invariant irreducible over a cyclic step extends by rescaling a generator intertwiner. Its ambiguity consists of the quotient characters and a prescribed descending determinant singles out one by fourth powering. Apply first to \(K/F_f\) and then to \(F_f/F\); uniqueness makes the intermediate descent invariant.

On the compact side, in any genuine odd-level presentation use
\begin{equation*}
\fitmath{.987\linewidth}{(\beta,D,\Lambda)\longmapsto
       (\beta,DK,\Lambda\circ N_{DK/D}).}
\end{equation*}
There is no valuation sign in \eqref{calc:232a}, \eqref{calc:233a} since both degrees are odd and the permutation determinant is trivial. For ramification degree \(a\) the matrix threshold changes from \(n=(s+1)/2\) to \(n'=(as+1)/2\). The field norm preserves the ordinary restriction: the trace of an element of grade \(n'\) reaches grade \(\lceil n'/a\rceil=n\), and terms of degree at least two have ground grade \(>s\).

For clarity, descent here needs only the ordinary midpoint. In a basis of powers of \(\beta\) the four weights \(-is,\ 0\le i<4\) are distinct modulo four. Isomorphic extended types have their characteristic polynomials agreeing to excess \(n\), meaning the coefficient of degree \(4-j\) differs in grade at least \(-js+n\) with \(4v_F\) as grade. Indeed the intersection argument preceding \eqref{calc:111c} gives the same chain and coefficient matrices differing in grade \(1-n=-s+n\). Expand the characteristic polynomial in the weighted basis. Using the same cyclic vector of grade zero, the two power bases then differ by \(1+\frP^n\). Conversely at this precision the companion matrices differ in that grade and corresponding nonzero field vectors give multipliers differing relatively by \(1+\frP^n\), by the distinct weights. This identifies the two extended groups, with character transport given by the ordinary character on the relative multiplier. At a fixed coefficient the label is unique: after translating the chain back by a field multiplier, an intertwiner commutes with \(\beta\) to relative grade \(n\), hence agrees modulo \(1+\frP^n\) with multiplication by its value at \(1\), by applying it to all four basis vectors.

These comparisons lift since \(an\ge n'\). In the product of conjugate multipliers defining the norm, the linear relative changes add inside the trace against \(\beta\), as the unperturbed multipliers commute with \(\beta\). Terms with two changes have trace grade at least \(2n'-as=1\). This is the transport identity of \eqref{calc:232a} and proves independence. For an invariant compact class average the polynomial over a cyclic step. Every conjugate agrees through the stated excess, and the constant term retains exact grade \(-4as\) upstairs. The ground polynomial has Newton slope of denominator four, hence gives a totally ramified quartic, and transport to it is legitimate. Its upstairs label is invariant by fixed-coefficient uniqueness. By Hilbert 90 it factors through the field norm and extends to the ground field multiplicative group. Its central discrepancy is a character of the cyclic quotient by the ground norm. The ambiguities are exactly these characters pulled back by \(N_{D/F}\), since \(D\) is linearly disjoint from the step and restriction identifies the cyclic quotients. They act by fourth powers on the centre, giving unique correction. To descend the ordinary law let \(m\) be the full degree
of the cyclic step and \(a\) its ramification index. An embedded
unit \(u\in U_D^n\) lies in the upstairs group at grade \(n'\)
since \(an\ge n'\). Its norm is \(u^m\), and the trace additive
character raises the prescribed ground phase to the same power.
The quotient of the two ground characters on \(U_D^n\) is
therefore killed by \(m\). It is trivial since the group is
pro-two and \(m\) is odd. For uniqueness, agreement to excess \(n'\) of two lifted ground polynomials implies ground excess \(\lceil n'/a\rceil=n\); transport to the same coefficient and use the same label argument. This also proves successive descent through the two steps.

Match at \(K\) by the direct comparison and descend on the opposite side with prescribed centre or determinant. Galois equivariance follows from the signed comparison, covariance of local factors, local converse and injectivity over \(K\), using the trace additive character. The two descents are mutually inverse by uniqueness.

\proofstep{2}{Signed factor powers under odd tame extension}\hypertarget{proofstep:5311145}{}  At the minimum the slope $s/4$
is an odd quarter and the test slopes are integral or
half-integral. Hence the tensors have positive slope.
The arithmetic power law follows as in Lemma~\ref{lem:one-tower}.
It remains to verify its compact hypothesis.

The compact powers use only the ordinary integral identities, before any identification with arithmetic induction. For scalar twists the two endpoints \eqref{eq:mscalar} and \eqref{eq:mscalarhigh} are evaluated at the same embedded coefficient, with the norm label and trace additive character. A scalar ordinary coefficient remains ordinary after tame norm pullback by the same trace and higher norm estimate, and the dominating scalar reference, a fourth power of a Tate root, obeys the power law too. For a test induced from an unramified quadratic \(H/F\) use the compact endpoint identity in step~\hyperlink{proofstep:3204449}{(4)} of the proof of Lemma~\ref{calcs:D1.1}, as explained after \eqref{calc:17}. It is the scalar formula over \(H\) with the valuation sign \((-1)^{v_{DH}}\) and the norm label. This operation commutes with lifting to \(K\) since the degrees are odd, and \(HK/H\) has degree \(M\).

It remains to treat a translate \(\tau_0\chi\) of a ramified
odd quadratic core. Write \(c_0,\vartheta\) for its compact
coefficient and label, \(H=F[c_0]\), \(R=D\otimes_F H\), \(t=\Sw(\tau_0)/2\),
\(h=\Sw\chi\), and \(a\) for the ordinary coefficient of
\(\chi\), zero at height zero. Write \(\chi_L=\chi\circ N_{L/F}\).
By Proposition~\ref{prop:tamelabel} the core lifts at \(c_0\).
On every embedded argument the lifted label is its \(M\)-th
power, since the permutation determinant is trivial. The
same holds for \(\Lambda\) and for the norm twists by
transitivity. The three numbers \(s/4,t,h\) are distinct.

If \(s/4\) or \(t\) is largest, respectively, take
\[
 (z,C,\Gamma,\Theta)=
 \begin{cases}
  (\beta+a,c_0,\Lambda\chi_D,\vartheta),&s/4>\max(t,h),\\
  (\beta,c_0+a,\Lambda,\vartheta\chi_H),&t>\max(s/4,h).
 \end{cases}
\]
Indeed on the dominant type of rank \(d\) and odd Swan \(b\),
at matrix grade \(l=(b+1)/2\) the trace has order at least
\(\lceil l/d\rceil>h/2\) and higher minors have order at
least \(\lceil 2l/d\rceil>h\). This proves the ordinary law
with the indicated shift both here and after tame lifting.
The dominant type stays minimal. Steps~(1) and~(2) of
Lemma~\ref{calcs:D1.1} give the central value
\[
 \frac{\psi_F(2\Tr_{D/F}z+4\Tr_{H/F}C)}
 {\Gamma(N_{R/D}(z+C))\,\Theta(N_{R/H}(z+C))},
\]
also when \(R\) splits. These determinant norms commute with extension,
so the value takes the \(M\)-th power.

If \(h>\max(s/4,t)\), use step~(3) of the same lemma
with \(C=c_0+a,\ \Theta=\vartheta\chi_H\). In
\eqref{eq:short-high} the two field arguments are
\(N_{H/F}(C)N_{R/D}(1+\beta/C)\) and
\(N_{R/H}(1+\beta/C)\). The last two norms are of principal
units. All arguments again commute with extension. The
reference \(w(\tau_0\chi)^4\) takes the required power by
rank two and tame induction at positive slope as in
Lemma~\ref{lem:one-tower}. This proves the compact power
identity in every order.

The pair conductors agree by Lemma~\ref{calcs:D1.1} and the
unequal slopes on the Weil side. To apply Lemma~\ref{lem:one-tower},
note that an unramified stabilizer of the compact source
has value \(z\) on \(\varpi_F\) satisfying \(z^4=1\) by the
centre and \(z^s=1\) by the standard endpoint at \(\beta\).
Thus it is trivial. Normalize the two determinants at
\(\varpi_F\) separately by unramified twists, using the same
twists on the compact side. Their norm pullbacks preserve
the comparison upstairs, since one can move the source
twist to the test. The power calculations apply unchanged
and the matching conductors allow us to undo both twists.
Lemma~\ref{lem:one-tower} therefore gives equality of signed
factors over \(F\), and
Lemma~\ref{rev-unequal-ranks} removes the Euler terms.
This proves \eqref{calc:240a} at the minimum. Moving a scalar
twist to the test gives the identities on its whole orbit.
For any two towers the images of a given parameter thus have
the same centre and the same gamma factors for all tests of
ranks one and two. Local converse identifies the images.
Since the descent for each tower is bijective, their inverses
also agree.

Write \(C(Y)\) for the resulting compact class at the minimum.
For any character \(\nu\), the scalar conductor comparison gives
\[
 \Sw(C(Y)\nu)=\Sw(Y\nu)=\max\{s,4\Sw\nu\}.
\]
Indeed the two slopes are distinct. If this number is odd
it is \(s\), and \(Y\nu\) is again minimal. In this case
\(C(Y\nu)\simeq C(Y)\nu\) by moving \(\nu\) to the tests,
using multiplicativity and Lemma~\ref{lem:loc-converse}.
Thus the rule \(Y\chi\mapsto C(Y)\chi\) is well defined.
Conversely if \(C(Y_1)\chi_1\simeq C(Y_2)\chi_2\) for
minimal \(Y_1,Y_2\), put \(\nu=\chi_1/\chi_2\).
The Swan of \(C(Y_1)\nu\) is odd, so
\(C(Y_1\nu)\simeq C(Y_2)\). Injectivity at the minimum
gives \(Y_1\nu\simeq Y_2\). This proves the inverse on
the full orbits, including the stabilizers.
\end{proof}

\subsection{Completion of the odd-conductor construction}\label{finish:thm:modd}

\begin{proof}[Proof of Theorem~\ref{thm:modd}]

Proposition~\ref{calcs:D6.1} gives the bijection and the
central character assertion. We recall how to read off its
inverse at the comparison field, writing \(s\) for the Swan
conductor there and \(n=(s+1)/2\). In both scalar formulas
of Lemma~\ref{lem:two-scalar-integrals} the label includes
its valuation character.

The matching partitions of Proposition~\ref{calcs:D2.19},
\ref{calcs:D5.4}, \ref{calcs:D5.5} and \ref{calcs:D5.22}
give the following constructions and inverses.
\begin{enumerate}
\item For a strict pair with first break $i<s/5$ and second
increment $l>i$, remove the quadratic inducing line
(Proposition~\ref{calcs:D2.9}) and adapt the same two coefficients in
the compact companion. Over the first quadratic field this is
the rank-two standard comparison with translated trace.
The displacement in Lemma~\ref{calcs:D2.22} changes $A+pc+c^2$
to $A+(p+D_0')c+c^2$. The ratio in \eqref{eq:mscalar} gives
the cubic character of Proposition~\ref{calcs:D2.23}. With $r_0=s-4i$,
power-basis transport has product precision
\[
 P=r_0+\min(r_0,2i)\ \ge\
 \begin{cases} n-i-\lfloor i/2\rfloor & s<6i,\\
                n-i & s>6i .
 \end{cases}
\]
Indeed $r_0>i$ and $P=2r_0$ or $s-2i$, respectively.
Thus $P>2i$ and $P+2i+l>s$. Multiplication and the ordinary
law survive transport, so the generator identities of
Lemma~\ref{calcs:D2.22} and Proposition~\ref{calcs:D2.24} invert the shift on
classes, retaining $2\Tr\Delta+2\Nm\Delta/c+(\Tr\Delta)^2/c$
at the upper endpoint.

\item For equal increments $u<s/5$ the quartic character is
recovered downwards. The fourth-norm correction on each grade,
including the critical one, depends only on higher grades
(Proposition~\ref{calcs:D2.26} and Lemma~\ref{calcs:D2.27}). The displaced polynomial
of Proposition~\ref{calcs:D2.28} then gives a representative of each compact
class. The same proposition proves independence of the presentation,
so the construction inverts the map on classes.

\item Otherwise the closed upper group at $s/5$ acts irreducibly.
The projective wild image is a symplectic binary space of
dimension four with that single break. Make the tame quintic
step if $5\nmid s$. The inverse polynomial of Proposition~\ref{calcs:D5.9}
supplies the isotropic planes, numbering $(15\cdot6)/(3\cdot2)=15$
by counting ordered bases. The gain of Lemma~\ref{calcs:D5.10}
inverts each branch up to the last grade. There the transporter
of Proposition~\ref{calcs:D5.11} pairs the cokernel of $x\mapsto x^4+ax^2+bx$
perfectly with the adjoint kernel, so the phase selects the coset.
Since there are fifteen planes, some Frobenius orbit has odd
length. Over the corresponding unramified extension,
Corollary~\ref{calcs:D5.13} and Proposition~\ref{calcs:D5.14}
remove the choice of plane. Propositions~\ref{calcs:D5.16}
and~\ref{calcs:D5.17} descend the class through the odd
unramified and quintic steps, respectively, when needed.
\end{enumerate}
This proves both signed scalar identities
\eqref{eq:mscalar} and \eqref{eq:mscalarhigh} in every case.

\proofstep{1}{Tests of rank two}\hypertarget{proofstep:3185403}{} 
An unramified quadratic induction gives the scalar calculation
over $F_2$ with the valuation sign $(-1)^{v_{DF_2}}$ on the
norm label. For an odd quadratic core use its ordinary
coefficient after the scalar translation. Only now use the
high coefficient calculation of \S\S\ref{app:D1}--\ref{sec:end-D1}. It covers depths $t>3s/8$.
For \(s>16e\) the ramified comparisons are already given
by Proposition~\ref{calcs:D2.7}. Assume henceforth \(s<16e\).
For the remaining ramified comparisons put $D_0=s/4$ and
write $2B$ for the least inducing break of the test after the
tame reductions. Let $t_0$ be the depth of its scalar-minimal
core, $t$ its translated depth, $h$ the scalar depth and
$M=\max(D_0,t,h)$. For a strict pair set $I=i/2$, $C=l/4$,
where $l$ is the least relative inducing break, and
$F_*=C+I/2$. The resulting range is
\[
                  3B\le t_0\le t<3D_0/2 .
\]
The strict case has $I/2<C\le(D_0-I)/3$.
Equality \(C=I\) would make \(l=2i\) even, hence \(l=4e\)
and \(i=2e\), forcing \(s\ge 2i+3l=16e\). For
$D_0>4C+I$ use the common relative coefficient Proposition~\ref{calcs:D4.16}. On the
other side use the norm average Proposition~\ref{calcs:D4.22} and Proposition~\ref{calcs:D4.30} above the
transition $F_*$ of \S\S\ref{app:D4}--\ref{sec:end-D4}, and Proposition~\ref{calcs:D4.24}, \ref{calcs:D4.31} at equality.
Below it the rows $I<C$ and $C<I$ are evaluated in
Corollary~\ref{calcs:D4.17}, \ref{calcs:D4.28} and Proposition~\ref{calcs:D4.4}, \ref{calcs:D4.10}--\ref{calcs:D4.25}, \ref{calcs:D4.31}--\ref{calcs:D4.32}, \ref{calcs:D4.37}--\ref{calcs:D4.45},
respectively. At equal increments use Proposition~\ref{calcs:D4.7} for $D_0>3I$,
and Proposition~\ref{calcs:D4.34}--\ref{calcs:D4.45} below that bound. In the last projective case
$D_0=5I/2$ apply the reduction of Proposition~\ref{calcs:D5.18}
and Lemma~\ref{calcs:D5.19}. In the notation of \eqref{calc:236a},
put $\epsilon=I/2-|D_0+v(c+q)|$. Proposition~\ref{calcs:D5.20}
covers $M\ge3I$ and also $M<3I$ with $B>2\epsilon$.
Use Proposition~\ref{calcs:D5.21} in the remaining range.
For $s<8e$ the changes to these bounds are those of
Propositions~\ref{calcs:D5.23} and~\ref{calcs:D5.26}.
These divisions are by
valuation of the same two norm expansions in \S\S\ref{app:D3}--\ref{sec:end-D3}. The endpoint
$M=t=3B$ is included in the closed unit ideal.

For the overlap in Proposition~\ref{calcs:D5.21}, the
valuation-basis calculation at \eqref{eq:trace237} verifies
both adjoint domains, including the two terms containing \(2\).

\proofstep{2}{Signed factors on scalar orbits}\hypertarget{proofstep:3188019}{}
By Lemma~\ref{rev-unequal-ranks} the Euler factors of each
pair and its dual are one. Hence \eqref{calc:240a} is equality
of epsilon factors in the same variable, and in particular of
their signed values. This holds on every scalar translate by
the last assertion of Proposition~\ref{calcs:D6.1}.
\end{proof}

\subsection{Scalar separation and quadratic restriction}

\begin{proposition}[Scalar converse for odd quartics]\label{calcs:D6.2}\label{calc:255bm}
Let \(Q\) be dyadic with \(|k_Q|\ge4\).
Two supercuspidal quartics of the same odd Swan \(N\ge9\)
are isomorphic if they have the same central character and
the same signed standard factors for every scalar twist.
By \eqref{calc:240a}, the same assertion holds for
irreducible Weil parameters. No common coefficient or
restriction on the different is required.
\end{proposition}
\begin{proof}
We prove a bounded form. Write \(N=4n+\rho,\ \rho=1,3\),
\(J=(N+1)/2,\ h=n+1\). It suffices to compare the untwisted
factor and the twists through height
\[
 H(N,Q)=
 \begin{cases}
 n &\text{if }\rho=1\text{ and }|k_Q|>4,\\
 h &\text{otherwise}.
 \end{cases}
\]
When height \(h\) is needed, one may omit all twists of that
height with any one prescribed leading coefficient. More precisely,
it suffices to use \(C=\pi^{-h}/x\) with \(x\) ranging over the
units whose residues belong to a fixed set \(\mathcal S\subset k_Q^\times\)
spanning \(k_Q\) over \(\mathbf F_2\). Here \(\pi\) is a ground
uniformizer and \(C\) is the ordinary coefficient of the twist.
Omitting one leading coefficient removes just one residue of \(x\).
The remaining \(|k_Q|-2\) nonzero residues span, since a proper
subspace has at most \(|k_Q|/2-1\) nonzero elements.
We also show that for fixed \(Q,N\) no smaller height suffices
uniformly over the compact types with matching centres.

Take ordinary odd compact data \((D_i,g_i,\xi_i)\), \(i=1,2\), at a character \(\psi\) of conductor exponent one. Thus \(v_{D_i}g_i=-N\). We use
\(A_i=\pi^{-n}/g_i,\qquad B_i=\pi^{h}g_i,\qquad A_i B_i=\pi .\)
Their grades are \(\rho,4-\rho\) respectively. Write \(a_i\) for whichever is a uniformizer and set
\begin{equation*}
\fitmath{.987\linewidth}{E_i(X)=N_{D_i/Q}(1+X a_i)=1+\sum_{k=1}^4 E_{ik}X^k,\qquad
 \Delta E_k=E_{1k}-E_{2k}.}
\end{equation*}
\proofstep{1}{Scalar equations at lower and upper heights}\hypertarget{proofstep:5315385}{}  For \(v_Q C=-t\), let \(\lambda\) have ordinary coefficient \(C\) above \(t/2\). The two scalar laws used below follow directly from the odd compact integral. At \(C=\pi^{-n}x,\ x\in\OO_Q\), dividing by the untwisted value gives, after canceling the common additive phase,
\begin{equation}\label{eq:calculation-83}
\fitmath{.86\linewidth}{\frac{\xi_1(1+xA_1)}{\xi_2(1+xA_2)}=
   \lambda(D_l(x))^{-1},\qquad
 D_l(x)=\frac{N(g_1)N(1+xA_1)}{N(g_2)N(1+xA_2)} .}
\end{equation}
One can also prescribe \(C\) on \(U_Q^{\lfloor n/2\rfloor+1}\),
including zero. All such lower tests have height at most
\(n\). For the upper comparison we take only \(C=\pi^{-h}/x\)
with \(\bar x\in\mathcal S\), of twist height exactly \(h\). This comparison
is used for \(\rho=3\) and, in the last unit calculation only,
for \(\rho=1,\ |k_Q|=4\). It gives
\begin{equation}\label{eq:calculation-84}
\fitmath{.86\linewidth}{\frac{\xi_1(1+xB_1)}{\xi_2(1+xB_2)}
   =\psi(\Tr g_1-\Tr g_2)\lambda(D_h(x))^{-1},
 \qquad D_h(x)=\frac{N(1+xB_1)}{N(1+xB_2)} .}
\end{equation}
Here and below norms and traces are taken in the respective coefficient fields. To see \eqref{eq:calculation-83}, the determinant twist on matrix grade \(J\) has the linear trace law because traces have grade at least \(\lceil J/4\rceil>\!n/2\), and higher minors have grades at least \(\lceil J/2\rceil>n\). The ordinary evaluation is at \(g_i+C\). For \eqref{eq:calculation-84} the direct averaging grade is \(2t+1\), and Fourier trace duality leaves \(g_i+C+\frP^{-2t}=(g_i+C)(1+\frP^{2t})\) in the period-four chain. Here \(2t\ge J\). At \(1+X\) in this last group the ordinary \(g_i\)-phase cancels, leaving just \(\psi(C\tr X)\lambda(\det(1+X))^{-1}\), identical on the two chains after a valuation basis identification. Thus the common residual sum cancels even at the middle grade. The scalar action at \(C\) is common by the centre. This leaves \eqref{eq:calculation-84}, including its constant trace phase.

\proofstep{2}{Coefficient precision from scalar variation}\hypertarget{proofstep:5317206}{}  Put \(l=\lfloor n/2\rfloor\) and \(l'=\lfloor h/2\rfloor\). Varying the lower part of the character in \eqref{eq:calculation-83} gives \(D_l(x)\in U_Q^{l+1}\) for all integral \(x\). In particular \(N(g_1)/N(g_2)\in U_Q^{l+1}\). For \(N(1+XA_i)\) the difference of the top coefficients has
valuation at least \(l+1+\rho\) by the bound at \(x=0\).
Thus the other three coefficient differences have valuation
at least \(l+1\). Indeed, drop the top term, divide the difference
by \(X\) and interpolate on three distinct nonzero residues.
These are lower tests, with no restriction on the residues.

For \(\rho=1\) this already concerns \(E_i\). For \(\rho=3\),
\(a_i=B_i\), and the top norm bound gives
\(v_Q(\Delta E_4)\ge l+2\) and \(E_{14}/E_{24}\in U_Q^{l+1}\).
The linear coefficient of \(N(1+XA_i)\) is \(\pi E_{i3}/E_{i4}\)
because \(A_i=\pi/a_i\). Hence \(v_Q(\Delta E_3)\ge l+1\).
On the allowed upper directions, \eqref{eq:calculation-84} gives
\(D_h(x)\in U_Q^{l'+1}\). Removing the cubic and quartic terms
modulo \(\pp_Q^{l+1}\), we recover \(\Delta E_1,\Delta E_2\)
at that precision from just two distinct residues in \(\mathcal S\).

Thus in all cases the four bounds on \(v_Q(\Delta E_k)\),
after subtracting \(l\), are \((1,1,1,2)\). The required bounds
are \(\lceil(J+k)/4\rceil\). After the same subtraction they are
\[
\begin{array}{c|cccc}
 N\bmod 8 & 1 & 3 & 5 & 7\\ \hline
 \text{required} &(1,1,1,2)&(1,1,2,2)&(1,2,2,2)&(2,2,2,2).
\end{array}
\]

\proofstep{3}{Recovering the missing digits by polarization}\hypertarget{proofstep:5318867}{}
For integral \(x,y\) use
\[
 U_i(x,y)=\frac{(1+xa_i)(1+ya_i)}{1+(x+y)a_i}
          =1+\frac{xy a_i^2}{1+(x+y)a_i}.
\]
In both remaining cases \(l\ge1\). Write
\(\Delta p_k=\Tr(a_1^k)-\Tr(a_2^k)\).
Modulo \(\pp_Q^{l+2}\), Newton's identities give
\[
 \Delta p_1=\Delta E_1,\qquad
 \Delta p_2=0,\qquad \Delta p_3=3\Delta E_3,\qquad
 \Delta p_k=0\quad(k\ge4).
\]
Indeed each nonlinear difference contains another nonunit,
\(2\in\pp_Q\) and \(\Delta E_4\in\pp_Q^{l+2}\).

Suppose \(\rho=3\), so \(a_i=B_i,\ h=l+l'+1\).
Take \(x,x'\) with distinct residues in \(\mathcal S\) and
\(y=\pi^{l'} b\) with \(b\) a unit. Compare the two polarizations with this same
\(y\). The untested factor \(1+ya_i\) cancels exactly, leaving
\[
 R_i=\frac{U_i(x,y)}{U_i(x',y)}
   =1+\frac{(x-x')y a_i^2}{(1+x'a_i)(1+(x+y)a_i)} .
\]
All four arguments \(x,x'+y,x',x+y\) have allowed residues. With
\(f(X)=(E_1(X)/E_2(X)-1)/X\), the phase of
\eqref{eq:calculation-84} at each is
\(\pi^{-h}(\Delta E_1-f(X))\).
In the power series for \(f\) the quadratic coefficient is
\(\Delta E_3\bmod\pp_Q^{l+2}\), and all higher coefficients
lie in \(\pp_Q^{l+2}\). In the four-term difference the constant
and linear terms cancel, the quadratic term contains \(2y\)
and all higher terms contain \(y\). Thus the difference belongs
to \(\pp_Q^{l+l'+2}=\pp_Q^{h+1}\) and the phase is trivial.
On the field side \(R_i-1\) has grade \(4l'+2\ge J\).
Since \(g_i=\pi^{-h}a_i\), the ordinary phase difference is
\[
 \pi^{-h}(x-x')y\,3\Delta E_3\pmod{\pp_Q}
\]
by the power sums above. Varying \(b\) gives
\(v_Q(\Delta E_3)\ge l+2\). For \(N\equiv7\bmod8\) we have
\(l'=l+1\). Now remove the cubic and quartic terms modulo
\(\pp_Q^{l+2}\) in the same two upper evaluations. Their
linear and quadratic columns have determinant \(xx'(x'-x)\),
a unit, which gives the last two bounds.

Suppose \(N=8l+5\), so \(a_i=A_i,\ n=2l+1,\ J=4l+3\).
Choose three units \(x_j\) of distinct residues and put
\[
 y_j=\pi^l b_j,\qquad M_t=\sum_{j=1}^3 b_j x_j^t,
 \qquad b_j\in\OO_Q,\quad M_1=0 .
\]
The matrix with rows \(x_j^t\), \(1\le t\le3\), is invertible
over \(\OO_Q\), so \(M_2,M_3\) are arbitrary and independent.
We evaluate \(\prod_j U_i(x_j,y_j)\) in two ways.

On the scalar side the phase in \eqref{eq:calculation-83} is
\(-\pi^{-n} f(X)\), with \(f(X)=X(D_l(X)-1)\).
Modulo \(\pp_Q^{l+2}\) its cubic and quartic coefficients are
\(\Delta E_2,\Delta E_3\) and all higher ones vanish, by expanding
the unit denominator. In the sum of
\(f(x_j)+f(y_j)-f(x_j+y_j)\) the linear terms cancel, the quadratic
and quartic mixed coefficients are even, and terms containing
\(y_j^2\) cost at least \(2l+(l+1)\ge2l+2\).
Thus the scalar phase is \(3\pi^{l-n}M_2\Delta E_2\bmod\pp_Q\).

On the field side the leading grade \(4l+2\) cancels because
\(M_1=0\), so the product is ordinary. Since \(g_i=\pi^{-n}/a_i\),
the linear terms of the product give the phase difference
\[
 \pi^{l-n}\sum_j b_j x_j\,
   \Delta\Tr\!\left(\frac{a_i}{1+(x_j+y_j)a_i}\right)
 \equiv 3\pi^{l-n} M_3\Delta E_3\pmod{\pp_Q}.
\]
Indeed the first power sum has multiplier \(M_1\), the second
vanishes at the required precision and \(x_j+y_j\equiv x_j\bmod\pp_Q\).
Products of two or more increments, after division by \(a_i\),
have a factor \(\pi^{2l}\) times a common integral series starting
in degree at least three. Their trace differences before
\(\pi^{-n}\) therefore lie in \(\pp_Q^{3l+1}\subseteq\pp_Q^{n+1}\).
Varying \(M_2,M_3\) separately gives
\(\Delta E_2,\Delta E_3\in\pp_Q^{l+2}\).

\proofstep{4}{Identifying compact classes from scalar equations}\hypertarget{proofstep:5321998}{}  In the bases \(1,a_i,a_i^2,a_i^3\), both uniformizer matrices now agree modulo chain grade \(J+1\): the last-column error for coefficient \(k\) has grade at least \(4v_Q(\Delta E_k)-k+1\). Consequently the \(g_i\) differ by grade at least \(J-N=1-J\), and the ordinary characters coincide. All nonzero field multipliers agree as cosets modulo \(1+\frP^J\), by their degree-three expansions with distinct valuation classes. Realize both inducing characters on the first group with this common coefficient. Their field quotient kills \(Q^\times U_{D_1}^J\). Apply the scalar equations again at
this common coefficient. The norm ratios are one and the
trace difference is zero. The quotient kills \(1+xA_1\)
for integral \(x\) and, when the upper tests are used,
\(1+xB_1\) for \(\bar x\in\mathcal S\). Put \(a=a_1\).

First suppose both families are used. For either \(T=A_1,B_1\),
the ratios \((1+(x+y)T)/(1+xT)\), with \(\bar x\in\mathcal S\)
and \(v_Q y=s>0\), supply all leading digits at grade
\(4s+v_{D_1}T\). The initial odd grades are spanned directly.
At grade two the squares \((1+xa)^2\) have leading digits
\(\bar x^2\), since \(2xa\) has grade at least five.
These span by the residue Frobenius. At grade \(4s+2\) for
\(s>0\), use \(R_1\) above with \(v_Q y=s\), taking \(x,x'\)
of distinct residues in \(\mathcal S\). The leading digit
runs through all nonzero residues as \(y/\pi^s\) varies.

It remains to treat \(a=A_1,\ |k_Q|>4\) using only lower tests.
The factors \(1+xa\) and \(U_1(x,y)\) supply grades \(4s+1\)
and \(4s+2\) for \(s\ge0\). At grade \(4s+3\) use
\[
 \frac{U_1(x,y)}{U_1(cx,y/c)}
 =1+\frac{xy(cx+y/c-x-y)a^3}
              {(1+(x+y)a)(1+(cx+y/c)a+xy a^2)}
\]
with \(c\) a unit of residue different from one.
For \(s>0\) take \(x=1,\ y=\pi^s b\) and vary the unit \(b\).
For \(s=0\) take \(x=y\) a unit. The leading digits are then
a fixed nonzero multiple of all nonzero cubes. Their additive
span is the whole residue field. Indeed the span of the cubes
is a finite subring containing one, and for \(q=|k_Q|>4\)
it contains at least \((q-1)/3>\sqrt q-1\) nonzero elements.

In either case the centre supplies the multiples of four.
Descending from \(U_{D_1}^J\) now kills every principal unit.
The centre gives the residue units as well. The untwisted
factor fixes the quotient at \(g_1\), of valuation coprime to
four. This proves equality of the full extended types.

\emph{Necessity of the height bound.}
Use the ordinary construction of \S\ref{sec:ordinary} with a
uniformizer \(a\) satisfying \(a^4+\pi^2 a=\pi\) and put
\(D=Q[a]\). This is Eisenstein and
\(\pi/a^4\in U_D^5\). Take \(g=\pi^{-n}/a\) for \(\rho=1\)
and \(g=\pi^{-h}a\) for \(\rho=3\). Its grade is \(-N\),
prime to four. Extend the ordinary character on \(U_D^J\)
to any field label. A second label will differ by a character
\(\eta\) trivial on \(Q^\times,\ g\) and \(U_D^J\).

Indeed \(\OO_D/\pp_D^4=k_Q[t]/(t^4)\) via \(a\mapsto t\).
For a unit with image \(V(t)\), define
\[
 \eta_j(V)=(-1)^{\Tr_{k_Q/\mathbf F_2}([t^j]\,tV'(t)/V(t))},
 \qquad j=1,3,\qquad \eta_j(a)=1 .
\]
The logarithmic derivative is additive on products and is
well-defined modulo \(t^4\). Both characters are trivial on
ground units and on \(\pi\), hence on \(g\), and \(J\ge5\).
At fixed coefficient the ratio of the two twisted factors is
\(\eta_j(g+C)^{-1}\) by \eqref{eq:mscalar} and
\eqref{eq:mscalarhigh}.

For \(\rho=3\), take \(j=1\). Through height \(n\), \(C/g\)
has grade at least three, while at height \(h\) the unit
\(1+g/C\) runs through all first digits. For \(\rho=1\)
the same character is invisible through height \(n-1\)
and is detected at height \(n\) by \(1+C/g\).
Finally if \(\rho=1,\ |k_Q|=4\), take \(j=3\).
Through height \(n\), \(1+C/g\) reduces to \(1+bt\),
with third logarithmic coefficient \(b^3\in\mathbf F_2\)
of absolute trace zero. At height \(h\), \(1+g/C\) reduces
to \(1+bt^3\) with arbitrary nonzero \(b\), and the third
coefficient is \(b\). A choice of nonzero trace separates
the two factors. This proves the asserted necessity.
\end{proof}

\begin{proposition}[Unramified quadratic restriction of odd quartics]\label{calcs:D6.3}\label{calc:255bn}
Let an odd quartic of Swan \(N\ge9\) over a dyadic
field \(Q\) have ordinary compact coefficient \(g\),
field \(D\), and label \(\xi\). For an unramified
quadratic extension \(H/Q\), the restriction of its Weil
parameter corresponds at the trace character to the coefficient
\(g\) on \(D_H=DH\), with label
\[
 \widetilde\xi(x)=(-1)^{v_{D_H}x}
                     \xi(N_{D_H/D}x).
\]
The restricted parameter remains irreducible and has the same
Swan. The assertion holds for every residue cardinality and
commutes with scalar translates.
\end{proposition}
\begin{proof}
Put \(J=(N+1)/2\). The coefficient \(g\) retains its order
over \(H\), and on grade \(J\) the quadratic term in the norm
has grade at least \(2J=N+1\). Thus the displayed label has
the required ordinary law at the trace character. The sign is trivial on \(H^\times\), so the central character is the norm lift of the original one. The parameter remains irreducible since the alternative would give an unramified quadratic induction of even Swan. The Swan is unchanged.

To prove equality of scalar standards, for a noninvariant character \(\nu\) of \(H^\times\) use the compact unramified quadratic endpoint calculation in step~\hyperlink{proofstep:3204449}{(4)} of the proof of Lemma~\ref{calcs:D1.1}. It uses the ordinary odd quartic type: below \(N/4\) the test endpoint has order \(-N\) and its quadratic unramified sign is minus one, while above \(N/4\) the relative test endpoint is a principal unit and the quartic endpoint has even order \(-4\Sw\nu\). Thus the compact root at the quadratic induction equals the standard root of the indicated lift against \(\nu\). By \eqref{calc:240a} and induction in dimension four, the latter agrees with the root of the restricted parameter against \(\nu\). The fourth power of the unramified induction constant is one.

An invariant \(\nu\) is a norm pullback of a character \(\mu\) over \(Q\). In both scalar formulas the same ground coefficient works upstairs. The norm labels and additive phases square their ground values with the additional field sign \((-1)^{\max(N,4\Sw\mu)}\). In the upper formula the fourth power of the scalar root also squares, by the unramified quadratic product for the scalar. These are precisely the signed factors from the product of the ground twist and its unramified quadratic translate, by the common conductor \(4+\max(N,4\Sw\mu)\). This proves the comparison for invariant characters as well. Conductors and trivial Euler factors agree by distinct slopes. The residue cardinality upstairs is at least four, so Proposition~\ref{calcs:D6.2} identifies the class. This proves actual restriction, and the same assertion on scalar translates follows by transferring the twist.
\end{proof}

\chapter{The common quadratic minimum}\label{ch:marks}

Suppose that the scalar minimum is $2m$ with $m$ odd. We now
minimize the conductor against quadratic tests. The resulting
conductor function determines a set of minimizing tests on each
side. We fix one such test and a presentation of it, and construct
the two maps of Proposition~\ref{prop:fixedmark}. Their inversion
requires separate arguments according to the restriction to the
quadratic inducing field.

\section{The minimum on the Weil and representation sides}\runningguide{Part \thepart\quad\S\thesection\qquad The minimum on the Weil and representation sides}
\label{sec:marks}

Let $m>1$ be odd. Fix an irreducible quartic $Y$ with irreducible
inertia of Swan $2m$ or a quartic supercuspidal $\Pi$ with
trivial unramified stabilizer at this minimum. For irreducible
Weil representations put
\[
 S(A,B)=\Sw(A\otimes B^\vee).
\]
On the linear side use the Swan conductor of the pair with the
second member dualized. In equal ranks the unramified line
contribution must be removed in passing from Artin to Swan
conductor. We identify quadratic tests on the two sides by
the standard rank-two correspondence. We use the term
\emph{mark} for a fixed minimizing quadratic test with its
ordinary presentation.

\paragraph{The normalized Swan inequality.}
For irreducible Weil representations put
\[
 d(A,B)=\frac{S(A,B)}{\dim A\,\dim B}.
\]
Then $d(A,B)\le\max\{d(A,C),d(B,C)\}$, with equality if
the two terms on the right differ. Indeed, on each positive
upper ramification group the normalized restrictions are
identical or have disjoint irreducible constituents by Clifford
theory. Once two restrictions agree they continue to agree
on all smaller groups. Up to the last index at which the three
restrictions fail to agree, two fixed pairs are disjoint.
For these pairs the integrands in the normalized Swan formula
are both one, the largest possible value. Beyond that index
all three integrands agree. Thus the two largest integrals coincide.

\begin{lemma}[The complete conductor function]\label{lem:ball}
On either side the minimum over irreducible quadratic tests is
$2m+u$, where $0<u<2m$ is odd. Every minimizer $T_0$ has Swan $m$.
For every irreducible quadratic test $Q$ one has
\begin{equation}\label{eq:ball}
 S(Y,Q)=\max\{2m+u,2S(T_0,Q)\},
\end{equation}
and the same identity with $\Pi$ in place of $Y$. On the
compact side $u=-k_0(\beta,\mathfrak A)$.
\end{lemma}
\begin{proof}
We assemble the calculations proved below. On the Weil side,
Proposition~\ref{calcs:E1.9} uses the normalized inequality
above and cancellation at the last ramification group to give
the formula with the minimum in the first entry.
Proposition~\ref{calcs:E1.12} computes its range and parity.

On the compact side, \eqref{calc:247b} identifies the critical
exponent and Proposition~\ref{calcs:E1.8} gives the formula for
one approximating test $T_*$. If $T_0$ also minimizes, then
$2S(T_*,T_0)\le 2m+u<4m$. Unequal slopes would give
$S(T_*,T_0)\ge 2m$, so $T_0$ has Swan $m$. If the third test has a different slope, the two quadratic
pair Swans with it agree by the strict slope rule. At common
Swan \(m\) the rank-two conductor comparison in the proof of
Lemma~\ref{calcs:E1.11} gives the normalized inequality for the
three quadratic tests. If $2S(T_*,Q)>2m+u$ then
$S(T_0,Q)=S(T_*,Q)$, and otherwise $2S(T_0,Q)\le 2m+u$.
Hence the formula is independent of the chosen minimizer.
\end{proof}

\begin{corollary}\label{cor:minball}
Every odd value of the conductor equals its minimum. The set
of all minimizers is exactly $S(T_0,Q)\le m+(u-1)/2$.
\end{corollary}
\begin{proof}
The second entry of \eqref{eq:ball} is even. Once the minimum
is known the assertion follows by comparison with that entry.
\end{proof}

\subsection{Cancellation and the first minimizing test}\label{app:E1}

We write the minimum as $2m+u$. On the compact side we apply the volume calculation of \S\ref{sec:normal} at the distance to the quadratic approximation. On the Weil side we use the criterion for the last nontrivial ramification group.

\begin{proposition}[The intrinsic cancelling digit in the even row]\label{calcs:E1.2}
Let \(Y\) be an irreducible rank-four Weil representation
with trivial unramified stabilizer and minimum Swan
\(s=2m\), where \(m>1\) is odd. For any ramified
quadratic \(P/F\) of break \(i<m/2\), put \(h=m-i\).
There is a unique nontrivial character of \(U_P^h/U_P^{h+1}\)
such that for every extension \(\chi\) to \(P^\times\) of
height \(h\), all slopes of \(Z=Y|_{W_P}\otimes\chi^{-1}\)
are strictly less than \(h\). For such an extension, the
test \(T=\Ind_{P/F}\chi\) has Swan \(m\) and satisfies
\begin{equation}\label{calc:241b}
\fitmath{.86\linewidth}{\begin{aligned}
 Y\otimes T^\vee&=\Ind_{P/F} Z,\\
 \Sw_F(Y\otimes T^\vee)&=4i+\Sw_P Z
                                                   <4m,\\
 w_F(Y\otimes T^\vee,\psi_F)&=w_P(Z,\psi_F\circ\Tr_{P/F}).
 \end{aligned}}
\end{equation}
Here the root number over \(P\) uses the raw trace character.
Every other nontrivial digit gives pair Swan \(4m\).
\end{proposition}
\begin{proof}
Work with a minimum member \(Y\) of slope \(b=m/2\).
A nontrivial Frobenius orbit of inertia constituents would
give an unramified self-twist by induction from its stabilizer.
Thus inertia acts irreducibly, since its cyclic quotient in
the Weil group contributes no multiplicity. The same cyclic
argument for tame inertia gives multiplicity one over wild
inertia, with orbit length odd and dividing four. Hence the
wild restriction is irreducible.
There is always a quadratic field in the indicated range.
Indeed \(m\ge3\) and a nontrivial sign on \(U_F^1/U_F^2\)
extends trivially on residue lifts and a uniformizer, giving
break one. For any such \(P\) denote its involution by \(\sigma\).
Herbrand restriction gives \(W_P^h=W_F^b\),
including the jump, and likewise for the open groups
just beyond it. On this group \(Y\) acts by a nontrivial
scalar. Indeed after an unramified normalization take
a finite quotient. The last lower group centralizes
wild inertia by the commutator bound, and wild
irreducibility gives the assertion. To see that this scalar comes from a character of \(P^\times\),
adjoin to the finite quotient over \(P\) the characters of
all \(q\) digits at grade \(h\), extended with finite order.
No jump above \(h\) is introduced. The last lower quotient
embeds additively into the residue field of the Galois extension
by the leading digit of the uniformizer displacement.
Frobenius acts there by \(x\mapsto ax^q\) for a nonzero \(a\),
so has at most \(q\) fixed points, also on the dual by
kernel--cokernel duality. Reciprocity gives \(q\) distinct
fixed characters already from the digits. They therefore
include the scalar of \(Y\). Twisting by
the inverse of any extension of this digit cancels the
scalar, whereas every other digit leaves all four slopes
at \(h\).

The quotient \(\chi^\sigma/\chi\) has exact Swan
\begin{equation}\label{calc:241c}
\fitmath{.86\linewidth}{h-i=m-2i}
\end{equation}
by \eqref{calc:129b}, since this integer is positive and odd.
Thus \(T\) is irreducible, and the induction formula
gives its Swan. Projection and the induction formulas
give \eqref{calc:241b}, since the fourth power of the quadratic
induction constant is one. If \(Z\) is irreducible
its slope \(b_Z\) satisfies
\begin{equation}\label{calc:241d}
\fitmath{.86\linewidth}{m-2i\le b_Z<m-i .}
\end{equation}
Indeed \(Z^\sigma\simeq Z(\chi/\chi^\sigma)\), and a
larger scalar slope than \(b_Z\) would change that slope.

There is also a field-independent formulation of Proposition~\ref{calcs:E1.2}.
The last scalar on \(W_F^b\) for an arbitrary
rank-two parameter of Swan \(m\) is intrinsic. Its
wild restriction is irreducible by oddness. There
are exactly \(q-1\) possible nontrivial scalar characters
there among all such tests, already realized for
any one of the fields \(P\) above. For the upper bound
repeat the fixed-character count over \(P\) in a common
finite quotient containing any proposed additional
test. For the lower bound take all the nonzero
digits in Proposition~\ref{calcs:E1.2}. Conjugation by \(\sigma\) fixes
each top digit by \eqref{calc:241c}. A test reduces the tensor
Swan below \(4m\) precisely when this character equals
that of \(Y\). This includes primitive tests and does
not assert that every such test is induced from \(P\).
\end{proof}

\begin{proposition}[The minimum over a quadratic inducing field]\label{calcs:E1.3}
In the even-row setting of Proposition~\ref{calcs:E1.2}, suppose
\(Y=\Ind_{P/F}V\), with \(P/F\) of
break \(i\). Write \(h=m-i\), \(L=m-2i\), and
\(V=\nu V_0\), where \(V_0\) has odd minimum Swan
\(r\) and \(\Sw_P\nu=h\). Then
\begin{equation}\label{calc:242a}
\fitmath{.86\linewidth}{{\begin{aligned}
 \min_{\chi:\,\Sw_P\chi=h}
  \Sw_F\left(Y\otimes
               (\Ind_{P/F}\chi)^\vee\right)
    &=4i+r+\max(r,2L)\\
    &=\begin{cases}
          2m+r,&r<2L,\\
          4i+2r,&r>2L .
       \end{cases}
 \end{aligned}}}
\end{equation}
The minimizing characters form the cosets through
\(\nu\) and \(\nu^\sigma\) of the characters of
break at most \(\lfloor r/2\rfloor\). These cosets
are disjoint for \(r<2L\) and coincide for \(r>2L\).
\end{proposition}
\begin{proof}
The permutation argument of \eqref{calc:238a} gives
\(i<m/2\). The representation \(V\) is irreducible on wild
inertia of \(P\), since a proper invariant subspace there
would induce a proper invariant subspace for wild inertia
of \(F\). Choose \(\nu\) so that \(V_0=V\nu^{-1}\) has
minimum Swan \(r\) under scalar twists.
The induction formula gives \(\Sw_P V=2h\).
The integral-break argument of Proposition~\ref{calcs:E1.2} on \(V\) and its
successive twists lowers the slope until it is nonintegral.
The resulting \(r\) is odd with \(0<r<2h\), since tame
restriction would contradict wild irreducibility.
Necessarily \(\Sw_P\nu=h\).
In particular \(\nu\) has the selected digit of Proposition~\ref{calcs:E1.2}.

Mackey restriction splits \(Z\) in Proposition~\ref{calcs:E1.2} as
\(V_0(\nu/\chi)\ \oplus\ V_0^\sigma(\nu^\sigma/\chi).\)
If the two character depths are \(a,a'\), counting
tame and unramified characters at depth zero, the
two Swans are \(\max(r,2a),\max(r,2a')\) by the
nonintegral slope. By \eqref{calc:241c} the quotient of the
characters has break \(L\), so
\(\max(a,a')\ge L\), and if one is \(<L\) the other
is exactly \(L\). This proves \eqref{calc:242a} and the equality
conditions. Parity excludes \(r=2L\).

The formula gives a sharp test for the unramified sign.
The standard roots of \(Y\) and its unramified quadratic
twist agree at conductor-one normalization, as do all
scalar-twisted roots, since their Swans are even.
At \(\chi=\nu\) the two quadratic-test roots differ
by \((-1)^{2m+r}=-1\) when \(r<2L\). If \(r>2L\),
every quadratic induction from this same field
has even tensor Swan, including the nonminimizers.
In fact the same maximum formula for the two summands
holds for characters of arbitrary depth. Either both
depths are \(\le r/2\) or they are equal and larger.
Thus the fixed inducing field cannot distinguish the
sign in this second range.

\proofstep{1}{Induced blocks in the odd-Swan test}\hypertarget{proofstep:5339877}{} 

At \(\chi=\nu\) both summands are induced from \(P\).
The first is \(\Ind_{P/F}V_0\).
If \(r>2i\), this is irreducible of odd Swan \(2i+r\).
Indeed its only slope is \((2i+r)/4\), and the
Swan of a constituent must be integral. If \(r<2i\),
the relative block extends uniquely to a rank-two
representation \(R\) trivial on \(W_F^i\).
This follows from \(W_P^i=W_F^i\cap W_P\) and
\(W_P W_F^i=W_F\) at the quadratic jump.
Then
\begin{equation}\label{calc:242b}
\fitmath{.86\linewidth}{\Ind_{P/F}V_0=R\oplus R\kappa_{P/F},
 \qquad Y=R\otimes\Ind_{P/F}\nu .}
\end{equation}
The tensor identity follows by projection.
When \(r>2L\) the second relative block also has Swan
\(r\), so the same dichotomy applies and Proposition~\ref{calcs:D6.1} or
rank two gives both summands. For \(r<2L\) the other
induction has Swan \(2i+2L=2m-2i<2m\).
In either case \eqref{calc:241b} itself computes the product of
two rank-two constants over \(P\) by the displayed
Mackey decomposition. These are arithmetic statements.
They do not construct a quartic compact type from the
tensor product in \eqref{calc:242b}.
\end{proof}

\begin{proposition}[Odd tame reduction in the even row]\label{calcs:E1.4}
Every arithmetic class of Proposition~\ref{calcs:E1.2} becomes
a quadratic induction of the form \eqref{calc:242a}
over a finite tame extension of odd degree. In the
resulting scale, its inducing break \(i\) and odd
relative minimum \(r\) can be chosen so that
\begin{equation}\label{calc:243a}
 i<2m/5,\qquad r\ge3i.
\end{equation}
The first summand of the aligned tensor is then an
irreducible odd quartic covered by Proposition~\ref{calcs:D6.1}.
These are assertions about Weil representations over
the auxiliary field; descent of an odd conductor test
and its compact construction are separate steps.
\end{proposition}
\begin{proof}
Let \(H\) be the finite image of wild inertia on
\(Y\). It is a nonabelian two-group acting irreducibly.
Choose a central element of order two in \(H/Z(H)\)
and a lift \(a\) in \(H\). Its commutators with \(H\)
are scalars, giving a nontrivial character of \(H\)
of order two since \(a^2\) is central. Thus the group
of quadratic self-twists of the wild restriction is a
nonzero binary vector space. Its dimension is at most
four by the distinct intertwining lines in the full
matrix algebra. The Weil group permutes its odd number
of nonzero elements, so there is an odd orbit.
The stabilizer defines a tame extension of odd degree,
since wild inertia fixes every character. The chosen
intertwining line is stable there by wild irreducibility,
so it gives a self-twist of the restricted representation.
Its square is trivial by Schur's lemma on wild inertia.
The two eigenspaces of the intertwiner give induction
from the corresponding ramified quadratic. All slopes
in the assertion are now taken in the new scale.

For the sharper bound use the least geometric
quadratic self-twist break, meaning the smallest
positive break of a quadratic character fixing the
wild restriction, measured on the upper groups of
the original field. The nonidentity characters at
that break form the nonzero part of a binary subspace.
Thus the same odd-orbit proof realizes this minimum.
It stays minimal after any tame extension, with the
usual scaling of positive upper groups.

In this scale write \(Y=\Ind_{P/F}(\nu V_0)\)
as in \eqref{calc:242a}. The wild restriction of \(V_0\) has a
quadratic self-twist of break \(l\le r/3\), after odd
tame extension if needed. For a relative quadratic
induction apply the rank-two bound preceding
Proposition~\ref{calcs:D2.16} to \(V_0\) over \(P\), with \(S=r\).
For a primitive relative block use the cubic in the proof
of Proposition~\ref{prop:tamelabel} and \eqref{calc:129a}. The extension can be taken over
the ground field by the argument of \eqref{calc:189f}.
If \(l<i\), the quadratic character descends from
the ground by the restriction bijection below \(i\)
used in Proposition~\ref{calcs:D5.2}. Twisting and inducing then gives a
smaller quadratic self-twist on wild inertia, impossible.
Thus \(3i\le r<2(m-i)\). This proves \eqref{calc:243a}.
Here the auxiliary tame extension for checking the bound
need not be included in the final field of definition.

In the remaining
region \(r>2(m-2i)\) of \eqref{calc:242a} write
\(a=2(m-i)-r .\)
Then \(a\) is odd and \(0<a<2i\), with \(a\le2m-5i\)
by \eqref{calc:243a}. Both summands of the aligned tensor are
irreducible odd quartics of common Swan \(2m-a\).
In the other region \(a>2i\) one has \(7i<2m\)
by \(3i\le r<2(m-2i)\), and the minimizing test has
odd tensor Swan \(2m+r\). These assertions concern the
Weil representations in the chosen odd tame scale.
Descending an odd conductor test or constructing its
automorphic counterpart is a separate problem.
\end{proof}

\subsection{Arithmetic and compact criteria for the minimum}

\begin{proposition}[Arithmetic tests detecting the unramified sign]\label{calcs:E1.5}
For \(Y\) as in Proposition~\ref{calcs:E1.2}, an irreducible
rank-two test distinguishes \(Y\) from its unramified
quadratic twist precisely when its tensor Swan is odd;
such a test must have slope \(m/2\). For tests induced
from \(P/F\) of break \(i<m/2\), an odd answer exists
exactly when \(r<2(m-2i)\) in the reducible-restriction
case of \eqref{calc:242a}, or when the scalar minimum
\(s_P\) of the irreducible restriction is odd. In the
latter case all detecting characters are the coset of
\eqref{calc:244a}. Primitive tests are included by
the same criteria over a tame cubic \(C/F\), with the
necessary and sufficient condition that the induced class
be invariant over its normal closure under the full
ground Galois group.
\end{proposition}
\begin{proof}
There is an exact criterion for distinguishing \(Y\)
from its unramified quadratic twist by rank-two factors.
Let \(Y\) be as in Proposition~\ref{calcs:E1.2}. For a character \(\chi\) of
a ramified quadratic \(P/F\) of break \(i<m/2\), put
\(h=m-i\), \(Z_\chi=Y|_{W_P}\chi^{-1}\).
Only irreducible tests of slope \(m/2\) can distinguish
the sign. Indeed at different slopes the tensor Swan
is eight times the larger slope, necessarily even,
and the inertia invariants vanish. At equal slopes
the invariants still vanish since \(Y\) is irreducible
on inertia and has dimension four. Scalar tests never
distinguish the sign as observed in \eqref{calc:242a}. The
unramified twist formula therefore makes odd tensor
Swan necessary and sufficient for an individual test.

\proofstep{1}{Quadratic inductions}\hypertarget{proofstep:5346709}{} 

Every induced test of Swan \(m\) is of the form
\(\Ind_{P/F}\chi\) for such \(P\)
and \(\Sw_P\chi=h\), by the permutation
bound and the induction formula. There are two cases.

\noindent\(\bullet\)\enspace If \(Y|_{W_P}\) is reducible, use \eqref{calc:242a}.
  An odd test exists exactly when \(r<2(m-2i)\),
  and the two cosets there give all characters producing
  an odd answer.

\noindent\(\bullet\)\enspace If \(Y|_{W_P}\) is irreducible, take its minimum
  scalar Swan \(s_P\). An odd test exists exactly when
  \(s_P\) is odd. In that case for any minimizing twist
  \(Z_{\chi_0}\), the complete set is
\begin{equation}\label{calc:244a}
\fitmath{.86\linewidth}{{\qquad
       \chi=\chi_0\delta,\qquad
       \Sw_P\delta\le\lfloor s_P/4\rfloor,
       \qquad
       \Sw_F(Y\otimes T^\vee)=4i+s_P .
       \qquad}}
\end{equation}
Indeed \(s_P<4h\) by Proposition~\ref{calcs:E1.2}, so any minimizing character
has height \(h\). An irreducible twist of odd Swan has
nonintegral slope and is necessarily minimal. Conversely
if \(s_P\) is odd, the strict slope rule gives exactly
the indicated coset. An irreducible restriction with
nontrivial unramified stabilizer has even \(s_P\).

In particular the second test requires only the restriction
and its scalar minimum. For an irreducible restriction
with trivial unramified stabilizer this minimum can be
found by successive cancellations using the fixed-character
count of Proposition~\ref{calcs:E1.2} at integral slopes. No enumeration of
the unit labels is required.

\proofstep{2}{Descent criterion for primitive tests}\hypertarget{proofstep:5348305}{} 

For a criterion allowing primitive tests as well,
one may also apply these two tests over the tame cubics
\(C/F\) of Proposition~\ref{calcs:D1.52}, at \(m_C=e(C/F)m\), subject to the
following descent condition. For each indicated quadratic
induction \(T_C\) require its restriction to the normal
closure \(L\) of \(C/F\) to be invariant up to isomorphism
under \(\Gal(L/F)\). This condition is
necessary and sufficient for \(T_C\) to descend as a
rank-two class. The cubic may be unramified or totally
ramified, and \(L/C\) is trivial or unramified quadratic.

Indeed the restrictions are irreducible by wild
irreducibility. For a cyclic cubic use extension over
the cyclic quotient. Otherwise the Galois group is
\(S_3\). First extend from \(L\) to its quadratic
subfield by the cyclic group of order three. The
three extensions are permuted by the involution, so
one is fixed. Extend it over the quadratic quotient.
Its restriction to \(C\) can differ from \(T_C\) only
by the character of \(L/C\), corrected if necessary
by twisting over \(F\) by the sign of \(S_3\).
This proves descent. The Swan of the tensor scales
by the odd ramification index, preserving parity.
Every primitive test occurs after one of these
restrictions by Proposition~\ref{calcs:D1.52}. Conversely each descended test
has the desired parity, whether primitive or induced.

The existence question is therefore reduced to the
two character criteria and a Galois condition in
degrees at most six before choosing the quadratic
step. Within a coset the Galois condition depends
on only finitely many unit digits, since unramified
twists over \(C\) extend over \(F\) by taking a root
of their Frobenius value. This gives a criterion for existence at a given \(Y\).
We use a separate argument for the compact detector in
Proposition~\ref{calcs:E1.8}.
\end{proof}

\begin{lemma}[The cancelling digit from tame scalar factors]\label{calcs:E1.6}
Normalize \(\psi_F\) to conductor ideal \(\pp_F\).
For \(R=Y\), or for an irreducible rank-two \(R\) of
Swan \(m\), define \(D_R\in F^\times/U_F^1\) by
\(w(R\mu)/w(R)=\mu(D_R)^{-1}\) for tame unitary
characters. If \(c\) is an ordinary coefficient of the
cancelling character over \(P\), then
\begin{equation}\label{calc:246a}
 D_R=(N_{P/F}c)^{\dim R/2}\pmod{U_F^1}.
\end{equation}
Let \(T\) be an irreducible representation of dimension two
and Swan conductor \(m\). Then \(\Sw_F(Y\otimes T^\vee)<4m\)
if and only if
\begin{equation}\label{calc:246b}
 D_Y=D_T^2\pmod{U_F^1}.
\end{equation}
The compact tame invariants are the determinants of the
coefficients, with residues as in \eqref{calc:246c}.
\end{lemma}
\begin{proof}
Write \(\varpi=\varpi_F\) and \(n=\dim R\). The
unramified twist formula forces \(v_F D_R=-nm/2\).
Choose \(P\) as in Proposition~\ref{calcs:E1.2}, and choose \(\chi\) with the
last scalar of \(R\) on \(W_P^h\). Let \(c\) be any
ordinary coefficient on \(U_P^{\lfloor h/2\rfloor+1}\)
with respect to \(\psi_P=\psi_F\circ\Tr_{P/F}\).
Thus \(v_P c=-m\), since the raw conductor ideal has
exponent \(1-i\). To verify \eqref{calc:246a} it remains
to take \(\mu(\varpi)=1\). This calculation requires no
induction presentation of \(R\). Write \(\mu_P=\mu\circ N_{P/F}\)
and \(\kappa=\kappa_{P/F}\). Apply \cite[4.9]{DeligneHenniart}
as in Proposition~\ref{calcs:D1.52}, first against \(R\) to
\(\kappa-1,\mu-1\), then against \(\chi\) to
\(R|_{W_P}\chi^{-1}-n,\mu_P-1\). The bounds for the
sums of breaks are \(i+0<m/2\) and \(<h\) by Proposition~\ref{calcs:E1.2}.
Induction in virtual dimension zero and the ordinary
Tate formula now give
\begin{equation*}
\fitmath{.987\linewidth}{\left(\frac{w_F(R\mu)}{w_F(R)}\right)^2
  =\frac{w_P(R|_{W_P}\mu_P)}{w_P(R|_{W_P})}
  =\left(\frac{w_P(\chi\mu_P)}{w_P(\chi)}\right)^n
  =\mu(N_{P/F}c)^{-n}.}
\end{equation*}
The ground ratio is multiplicative in these \(\mu\)
by the same 4.9 applied to two tame differences against
\(R\). It therefore has odd order, and the square
determines it uniquely. This proves \eqref{calc:246a}.

The digit of \(\chi\) is equivalent to the nonzero
residue \(\overline{\varpi^m N_{P/F}c}\). For fixed \(P\),
the leading coefficients of \(c\) pair perfectly with
the last unit grade by the trace conductor. Multiplying
\(c\) by a unit multiplies the norm residue by the square
of its residue, a bijection. The cancellation criterion
of Proposition~\ref{calcs:E1.2} therefore proves the asserted equivalence for
every irreducible rank-two \(T\) of Swan \(m\).

\proofstep{1}{Compact determinant residues and the test invariant}\hypertarget{proofstep:5353506}{} 

For a compact quartic \(\Pi\) in the row under consideration
let \(D/F\) be its totally ramified quartic defining field,
\(\beta\) a simple coefficient of level \(2m\) on the full
chain. For a rank-two compact test \(\tau\) of Swan \(m\)
let \(E/F,\gamma\) denote its ramified quadratic field
and coefficient of level \(m\). Put
\begin{equation*}
\fitmath{.987\linewidth}{A=\overline{\varpi^m\beta^2},\qquad
 B=\overline{\varpi^m\gamma^2}\quad\text{in }k_F^\times.}
\end{equation*}
Then the compact tame variations in the same convention have
classes \(\det_F\beta,\det_F\gamma\) respectively, and
\begin{equation}\label{calc:246c}
\fitmath{.86\linewidth}{\overline{\varpi^{2m}\det_F\beta}=A^2,\qquad
       \overline{\varpi^m\det_F\gamma}=B.}
\end{equation}
The residue identities follow by taking norms of the
normalized squares and using injectivity of squaring.

For the variations let \(G\) denote either coefficient,
\(l\) its level and \(\frP\) the corresponding chain
radical. On \(1+\frP^l\) take the inverse trace
character of \(G\), extended by zero as a matrix test
function. The original Godement--Jacquet integral against
a matrix coefficient of a vector carrying the top character
is nonzero and unchanged by a tame determinant twist.
The trace dual of \(\frP^l\) is
\(\frP^{1-l}\) at this normalization, by the
full-chain entry ideals. Hence the Fourier support is
\(\pm G+\frP^{1-l}=\pm G(1+\frP)\).
The dual matrix coefficient acquires just
\(\mu(\det G)^{-1}\) there, since both ranks are even
and \(\det(1+\frP)\subset U_F^1\).
The functional equation proves the assertion. It uses
only the top character of the quartic stratum.

Consequently if \(Y\) matches the standard tame twist
quotients of \(\Pi\), and \(T\) is the known parameter
of \(\tau\), \eqref{calc:246b} is precisely the condition \(A=B\).
This gives a necessary test on a proposed correspondence
before making any choice of the remaining labels.
\end{proof}

\begin{lemma}[The best quadratic approximation of an even coefficient]\label{calcs:E1.7}
For the even quartic coefficient of \eqref{calc:246c},
put \(b=\varpi^{(m+1)/2}\beta\). There is an
Eisenstein quadratic \(f\) maximizing
\(v_Df(b)-4=\delta\) among all monic quadratics;
\(\delta\) is positive, odd, and independent of the
chosen quartic uniformizer. If \(E=F[z]\), \(f(z)=0\),
then every monic quadratic \(g\) satisfies
\begin{equation}\label{calc:247a}
 v_Dg(b)-4=\min\{\delta,2v_Eg(z)-4\}.
\end{equation}
The corresponding quadratic coefficient operator \(\gamma\)
satisfies
\begin{equation}\label{calc:247b}
 \nu_{\mathfrak A}(\beta-\gamma)
 =k_0(\beta,\mathfrak A)=-u,\qquad
 u=2m-\delta\text{ odd},\quad 0<u<2m.
\end{equation}
The coefficient determinant is given by \eqref{calc:247c};
below the ordinary midpoint, the character data can affect
the conductor separately.
\end{lemma}
\begin{proof}
Take \(D,\beta,\varpi\) as in \eqref{calc:246c}. Choose any uniformizer
\(w\) of \(D\), put \(a=(m+1)/2\) and \(b=\varpi^a\beta\).
The elements \(1,w,b,bw\) have orders \(0,1,2,3\) in
\(D\), so form a basis adapted to the full chain. Write
\begin{equation*}
\fitmath{.987\linewidth}{b^2=C_0+C_1w+C_2b+C_3bw,\qquad C_j\in F,
          \qquad f(X)=X^2-C_2X-C_0 .}
\end{equation*}
The distinct orders modulo four give \(v_F C_0=1\)
and \(v_F C_j\ge1\) for \(j>0\). Thus \(f\) is Eisenstein,
with a root \(z\) generating a ramified quadratic \(E/F\).
Set
\(\delta=v_D f(b)-4,\qquad u=2m-\delta .\)
The residual value \(f(b)=C_1w+C_3bw\) is nonzero since
\(F[b]=D\), and has odd valuation. Hence \(\delta\)
is positive and odd. It is the largest value of
\(v_D g(b)-4\) for a monic quadratic \(g\in F[X]\).
Indeed \(g(b)-f(b)\), when nonzero, has even valuation.
Comparing the affine polynomial \(g-f\) at \(b,z\)
in their respective valuation bases gives \eqref{calc:247a},
including the case \(g(z)=0\). Thus the maximum
is independent of \(w\).

Let \(\mathfrak A\) be the chain order, with radical
\(\frP\). Make the space an \(E\)-space by sending
the two pairs \(1,b\) and \(w,bw\) to the two copies of
\(1,z\). Write \(Z\) for the operator of multiplication by
\(z\) and \(\gamma=\varpi^{-a}Z\). The chain is
\(E\)-stable, with the two summands offset by one grade.
The actions of \(b,Z\) agree on \(1,w\), and their
difference on \(b,bw\) has values \(f(b),wf(b)\).
This gives \(\nu_{\mathfrak A}(\beta-\gamma)=-u\).
Lemma~\ref{lem:quartic-common-restriction}, applied with
displacement \(t=\delta\), gives both bounds for the critical
exponent in \eqref{calc:247b} by projection and commutation.
Simplicity at truncation zero gives \(u>0\).

In particular the approximation by the repeated quadratic
coefficient is an equivalent simple stratum at truncation
\(u\). Indeed \(\gamma\) is minimal over \(F\), since
its quadratic level \(m\) is odd, and its level on the
full chain is \(2m\). This proves the claimed approximation
also when the critical grade lies below the ordinary
midpoint. At these grades the simple character itself
must be transferred recursively.

\proofstep{1}{Coefficients over an arbitrary quadratic test field}\hypertarget{proofstep:5358963}{} 

Let \(P/F\) be ramified quadratic with a coefficient
\(c\) of order \(-m\) in \(P\). Put \(g\) equal to
the Eisenstein polynomial of \(\varpi^a c\). Taking
the determinant over \(D\) first gives
\begin{equation}\label{calc:247c}
\fitmath{.86\linewidth}{v_F\det_F(\beta\otimes1-1\otimes c\mid D\otimes_F P)
      =-4m+\min\{\delta,\,2v_E g(z)-4\}.}
\end{equation}
In fact the first determinant is \(\varpi^{-2a}g(b)\).
Its excess over the unaligned valuation is positive
precisely when the two normalized-square residues agree,
by reduction of the constant terms after division by
\(\varpi\). Formula \eqref{calc:247c} concerns the coefficient
determinant. Below the ordinary midpoint the character
data can affect the conductor independently of it.
\end{proof}

\begin{proposition}[An odd compact detector in the even row]\label{calcs:E1.8}
For the compact class of \eqref{calc:247a}, there is a rank-two supercuspidal \(\tau_0\) of Swan \(m\) such that every rank-two supercuspidal \(\tau\) satisfies
\begin{equation}\label{calc:248a}
\fitmath{.86\linewidth}{{S(\Pi,\tau)
          =\max\{\,2m+u,\ 2 S(\tau_0,\tau)\,\}.
        }}
\end{equation}
The exact minimum \(2m+u=4m-\delta\) is odd, and its locus is \(S(\tau_0,\tau)\le m+(u-1)/2\). These are precisely the tests with odd answer and separate \(\Pi\) from its unramified quadratic twist by a factor of \(-1\) at conductor-one normalization. This determines conductors and the twist response; the absolute phase at \(\tau_0\) remains to be calculated.
\end{proposition}
\begin{proof}
For a cuspidal pair write \(S(\pi,\tau)\) for the Rankin--Selberg Swan of \(\pi\times\tau^\vee\), including the usual common-inertia correction in equal ranks. The argument uses no correspondence in rank four.

We use the truncation criterion and the two volume formulas
proved in \S\ref{sec:normal}.

Let \(\Theta\) be the endo-class of \(\Pi\). In \eqref{calc:247b}
the equivalent quadratic simple stratum at truncation \(u\)
allows a simple character for \(\gamma\) agreeing with the
given one on \(H^{u+1}\), by the first reduction in the
proof of the lemma in \cite[\S5.3]{BH17}, with \(k=u+1\).
Transfer this simple character to the single copy of \(E\)
and take any maximal simple type extending it. Denote the
resulting rank-two class by \(\tau_0\), with endo-class
\(\Theta_0\). Its normalized level is \(m/2\), and
\(\mathbb A(\Theta,\Theta_0)\le u/4\).
At \(z=u/4\) the truncation index on the period-four order is
\(u-1\). By \eqref{calc:247b} the stratum for \(\beta\) is
still simple at this index, since \(u-1<-k_0(\beta,\mathfrak A)\).
Its truncated class therefore has degree four, while that of
any quadratic test has degree at most two. The truncation
criterion gives \(\mathbb A(\Theta,\Upsilon)\ge u/4\) for
every rank-two class \(\Upsilon\), with equality at \(\Theta_0\). The
ultrametric inequality now gives
\begin{equation*}
\fitmath{.987\linewidth}{\mathbb A(\Theta,\Upsilon)
     =\max\{u/4,\mathbb A(\Theta_0,\Upsilon)\}.}
\end{equation*}
Put \(d=m/2\) and let \(v\) be the level of \(\tau\).
If \(v\ne d\), the two pair Swans are \(8\max(d,v)\)
and \(4\max(d,v)\), giving \eqref{calc:248a} since \(u<2m\).
If \(v=d\), the quadratic test is scalar-minimal because \(d\)
is half-integral and nonintegral. With
\(x_0=\mathbb A(\Theta_0,\Upsilon)\) the formulas give
\[
 S(\Pi,\tau)=4\bigl(d+\max\{u/4,x_0\}\bigr),\qquad
 S(\tau_0,\tau)=2(d+x_0).
\]
This proves \eqref{calc:248a}, including the self-pair at
\(\tau_0\) where \(2S(\tau_0,\tau_0)=2m\).

At equal depth the strict drop \(S(\Pi,\tau)<4m\)
is equivalent to the residue equality \(A=B\) in \eqref{calc:246c}.
Indeed this is true for the quadratic pair in \eqref{calc:248a}
by its top simple characters. To see it in a common
period-two chain, the two leading maps between the
one-dimensional grades are invertible and their cyclic
product after normalization is the indicated residue.
Diagonal changes of basis match them exactly for equal
products. For different products no intertwiner exists
even for the top characters. In fact intertwining by
\(G\) implies
\(\gamma_1G-G\gamma_2\in\frP_2^{1-m}G+ G\frP_2^{1-m}\)
by trace duality on the intersection of the two
level-\(m\) lattices. Squaring the actions and multiplying
by \(\varpi^m\) gives equality of the two products on
the nonzero leading map of \(G\), a contradiction.
Finally \(\overline{\varpi^m\gamma^2}=A\) for the
approximant by \eqref{calc:247b}. This proves the compact counterpart
of the criterion in Lemma~\ref{calcs:E1.6}, including all rank-two labels.
The formula computes conductors and the response to
an unramified twist. It does not compute the absolute
phase at \(\tau_0\).
\end{proof}

\subsection{The conductor function and the first defect}

\begin{proposition}[The arithmetic conductor function at a minimizer]\label{calcs:E1.9}
Let \(T_0\) minimize
\(S(Y,T)=\Sw_F(Y\otimes T^\vee)\)
among irreducible rank-two parameters, and put
\(M_Y=S(Y,T_0)\). Then \(T_0\) has Swan \(m\), and
\begin{equation}\label{calc:249a}
 S(Y,T)=\max\{M_Y,\,2S(T_0,T)\}
\end{equation}
for every irreducible rank-two \(T\). Any odd answer
therefore attains an odd minimum, whose full locus is
\(S(T_0,T)\le(M_Y-1)/2\). For a proposed compact and
arithmetic pair, the single equality \eqref{calc:249b}
at a compact approximating test determines all rank-two
pair Swans, while its absolute signed factor remains separate.
\end{proposition}
\begin{proof}
A minimizer \(T_0\) exists by integrality and has
Swan \(m\) by Proposition~\ref{calcs:E1.2}. Minimality gives $d(Y,T_0)\le d(Y,T)$. By the normalized Swan
inequality at the start of \S\ref{sec:marks}, the
two largest of $d(Y,T_0),d(Y,T),d(T_0,T)$ coincide. Thus
$d(Y,T)=\max\{d(Y,T_0),d(T_0,T)\}$. Multiplication by eight
gives \eqref{calc:249a}. The second entry is even, so a test with odd Swan attains the minimum. For an odd minimum the full locus is \(S(T_0,T)\le (M_Y-1)/2\).

In the situation of \eqref{calc:242a}, if \(r<2L\), the global
minimum is consequently \(2m+r\). Every odd test is
then induced from this same \(P\). To see this, if
\(T|_{W_P}\) is irreducible put
\(U=T|_{W_P}\nu^{-1}\). Its slope is at least \(L\),
since \(U^\sigma\simeq U(\nu/\nu^\sigma)\).
Thus
\(S(Y,T)=4i+\Sw_P(V_0\otimes U^\vee)\)
is even by different slopes. A reducible restriction
gives induction by Clifford theory. If \(r>2L\), the
same argument shows an odd test must instead have
irreducible restriction and \(\Sw_P U=r\),
since unequal slopes give twice a rank-two Swan.
This gives a second formulation of the remaining
parity problem in terms of rank two.

With the local rank-two correspondence in hand, \eqref{calc:248a}
and \eqref{calc:249a} reduce the full comparison of rank-two Swans
for a proposed pair \(\Pi,Y\) to one equality
\begin{equation}\label{calc:249b}
\fitmath{.86\linewidth}{S(Y,T_0^{\,\mathrm{app}})=2m+u,}
\end{equation}
where \(T_0^{\,\mathrm{app}}\) is the parameter of any
approximating \(\tau_0\) from \eqref{calc:248a}. Indeed the right
side is odd and hence determines the minimum on both
sides. In particular, matching the single conductor in
\eqref{calc:249b} supplies a test that separates the unramified
quadratic twists. It does not fix the absolute signed
factor at that test.
\end{proof}

\begin{proposition}[The first defect and different exponent four]\label{calcs:E1.10}
The compact approximation defect \(\delta=1\) is
equivalent to wild different \(w_{D/F}=1\), hence to
different exponent four, and gives compact minimum
\(4m-1\). For any totally ramified quartic \(D/F\)
of this different and any character \(\lambda\) of
Swan \(2m-1\), the representation
\(Y=\Ind_{D/F}\lambda\) is
wild-irreducible of Swan \(2m\). For every irreducible
rank-two \(T\) of Swan \(m\),
\begin{equation}\label{calc:250a}
 S(Y,T)=
 \begin{cases}
 4m-1,&D_T^2=D_Y\pmod{U_F^1},\\
 4m,&\text{otherwise}.
 \end{cases}
\end{equation}
Matching the angular residue of \(D_Y\) with the compact
one therefore matches all these pair Swans, without an
identification of the finer labels.
\end{proposition}
\begin{proof}
Write \(\beta\) for a coefficient of the last digit
of \(\lambda\) for the raw trace character. Thus
\(v_D\beta=-2m\). Here \(D_Y\) has angular residue
\(\overline{\varpi^{2m}D_Y}=(\overline{\varpi^m\beta^2})^2\).

For the first assertion about \(\delta\), let the
Eisenstein polynomial of \(w\) be \(X^4+\sum a_jX^j\).
The derivative has order four exactly when \(v_F a_1=1\).
In \(\OO_D/\pp_D^2\) a squared unit
is constant, so
\(\varpi^m\beta^2=(\varpi/w^4)^m(w^{2m}\beta)^2\)
has nonzero linear digit exactly in this case, since
\(m\) is odd and \(w^4/\varpi=-\sum(a_j/\varpi)w^j\).
In \eqref{calc:247a} dividing \(f(b)\) by \(\varpi\) only subtracts
a ground term and a term of order at least two from
this normalized square. This proves the equivalence.
Conversely, when \(w_{D/F}=1\) the normalized square
minus its ground residue lift is itself a uniformizer,
so \(\beta\) necessarily generates \(D\).

Now take \(P/F\) as in Proposition~\ref{calcs:E1.2}, \(h=m-i\), and
\(\chi\) of height \(h\) with top coefficient \(c\)
chosen so the two normalized squares have the same
residue. Such a character always exists. Write \(J=DP\)
and use the extension of \(v_F\) to the algebraic closure.
The normalized square in \(P\) differs from its ground
residue lift by order at least \(1/2\), and that in
\(D\) by exactly \(1/4\). Since \(1/4<2e\), factoring
the difference gives
\(v_F(\beta-c)=-m/2+1/8 .\)
It follows that \(J/F\) is totally ramified of degree
eight and \(z=\varpi_P^m(\beta-c)\) is a uniformizer.
In particular with the conductor-one additive character
\(x\mapsto\psi_P(\varpi_P^{-i}x)\), the translated
coefficient \(\varpi_P^i(\beta-c)\) has exact odd level
\(4h-1\) over \(P\).

To check the new different, put
\(v=\varpi^m\beta^2-[\overline{\varpi^m\beta^2}]\),
a uniformizer of \(D\). Its three nontrivial conjugate
differences have \(F\)-valuation \(1/3\). Indeed the
translated Eisenstein polynomial divided by the displacement
has constant term of valuation one by the different,
and both other nonleading coefficients have valuation
at least one. Factoring the differences of squares as
before gives \(v_F(z_j-z)=1/6\) for the three conjugates
over \(P\). Thus the different of \(J/P\) has exponent
\(3\cdot8/6=4\). Transitivity gives
\(w_{J/P}=1,\qquad w_{J/F}=4i+1,\qquad w_{J/D}=4i-1 .\)
For \(v_J y\ge4h-2\), the traces into \(D,P\) have
orders at least \(2m-1,h\), respectively. The quadratic
norm remainder into \(D\) has order at least
\(4h-2\ge2m\), and the nonlinear terms into \(P\)
have order at least \(2h-1>h\). Hence
\begin{equation*}
\fitmath{.987\linewidth}{\frac{\lambda(N_{J/D}(1+y))}{\chi(N_{J/P}(1+y))}
      =\psi_J((\beta-c)y).}
\end{equation*}
The last grade is exactly \(4h-2\), since
\(v_J(\beta-c)=-4m+1\) and the raw additive conductor
exponent is \(-4i\). By Mackey and induction,
\(Y|_{W_P}\chi^{-1}\) has Swan \(4h-1\).
It is isoclinic of slope \(h-1/4\). Indeed the
permutation breaks of \(J/P\) are at most its permutation
Swan one, and beyond them the upper index changes by
\(x\mapsto4x-1\), so the character and all its conjugates
have just this common upper break in the induced
representation. The denominator four forces irreducibility,
and odd Swan gives wild irreducibility as in the proof of Proposition~\ref{calcs:D6.1}.
This also proves wild irreducibility of \(Y\). Its
Swan is \(2m\) by induction, giving a scalar minimum.

The induced test has pair Swan \(4i+4h-1=4m-1\).
Equations \eqref{calc:246a} and \eqref{calc:249a} now give the asserted
residue and minimum. Any other aligned test has Swan
strictly below \(4m\) and therefore the very same value,
including primitive tests. All unequal slopes are
already determined by the strict slope rule. This proves
\eqref{calc:250a}.
\end{proof}

\begin{lemma}[Rank-two refinements at a prescribed pair conductor]\label{calcs:E1.11}
Let \(T\) be irreducible of rank two and odd Swan
\(m\). Then \(S(T,T)=m\). For every integer
\(m<k<2m\), there are \(q=|k_F|\) irreducible
rank-two classes \(T_j\), including \(T\), all of
Swan \(m\), such that
\begin{equation}\label{calc:251a}
\fitmath{.86\linewidth}{S(T_j,T_{j'})=k\quad(j\ne j').}
\end{equation}
\end{lemma}
\begin{proof}
Write \(m=2a-1,\ l=k-m\). We first construct the compact
classes and then check the passage of their pair conductors to
the Weil side. On the compact side
use a coefficient \(\gamma\) of level \(m\) in a
ramified quadratic \(E\), with period-two radical
\(\frP\). The required endo-class distance is \(l/2\), since \S\ref{sec:normal} gives pair Swan
\(m+2x\) at distance \(x\in[0,m/2]\) for these classes. The value
at zero gives the self-pair assertion. The distance is
\(l/2\) exactly when the simple characters intertwine
at \(H^{l+1}\) and do not intertwine at \(H^l\),
by the truncation criterion of \S\ref{sec:normal}. We construct the classes on the
same chain.

If \(l\ge a\), both groups are ordinary matrix groups.
Vary \(\gamma\) by matrices \(X_j\) of order at least
\(-l\), including zero. They preserve the leading
action of \(\gamma\), so all coefficients are minimal
quadratic. In detail, multiplication by \(\varpi^a\)
gives a chain shift of one invertible on successive
grades. Its trace lies in \(\pp_F\) and its
determinant has order one, giving an Eisenstein
polynomial and the same stable chain. Take any
extending simple characters, retaining the given one
at zero. They agree on \(1+\frP^{l+1}\).

\noindent\(\bullet\)\enspace For even \(l\) choose the trace residues of \(X_j\)
  at order \(-l/2\) all distinct, using a single diagonal
  entry. They cannot be changed by \(\frP^{1-l}\).

\noindent\(\bullet\)\enspace For odd \(l\) take \(X_j=\gamma\varpi^{(m-l)/2}D_j\)
  with \(D_j\) diagonal and trace residues all distinct.
  The determinant changes at order \(-(m+l)/2\) by
  pairwise distinct digits, by expansion of
  \(\det(1+\varpi^{(m-l)/2}D_j)\).
  A further change by \(\frP^{1-l}\) is invisible
  there, since its relative order is at least \(m-l+1\)
  in the chain.

Intertwining at \(1+\frP^l\) would give a
common element of the two coefficient cosets modulo
\(\frP^{1-l}\) after conjugation of one, by
trace duality on the intersection. The displayed trace
or determinant obstruction excludes this.

If \(1\le l<a\), the simple character is on
\(U_E^1(1+\frP^a)\), with the ordinary law on
the matrix part. Multiply its field character by the
\(q\) extensions to \(U_E^1\) of the characters of
\(U_E^l/U_E^{l+1}\), one per character and choosing the
trivial extension at zero. They are trivial on
\(U_E^{l+1}\), so preserve the ordinary law and give
agreement on \(H^{l+1}\). They are distinct on \(U_E^l\).

For the intertwining check, an intertwiner \(G\) at \(H^l\)
would intertwine the common ordinary character at
\(1+\frP^a\). With \(d=\nu_{\mathfrak A} G\)
duality gives
\begin{equation*}
\fitmath{.987\linewidth}{\gamma G-G\gamma\in\frP^{1-a}G+
              G\frP^{1-a}\subset\frP^{d+1-a}.}
\end{equation*}
Writing \(z=\varpi^a\gamma\), the commutator of \(z\)
with \(G\) has order at least \(d+1+a\).
In the adapted basis \(1,z\) this means \(G\) differs
from multiplication by \(G(1)\) by order at least
\(d+a\). Thus \(G\in E^\times(1+\frP^a)\).
This group normalizes and fixes each of the simple
characters, by the field action and inner conjugation
on the character domain. Hence it cannot intertwine
the different restrictions on \(U_E^l\).
This gives the desired compact distances also at the smaller grades.

For the passage to the Weil side we verify directly that the
compact pair Swan at common odd level scales under tame
restriction of the two parameters. This avoids assuming pair
compatibility as part of the standard correspondence. Write
\(z_i=\varpi^a\gamma_i\) for the two uniformizers and put
\[
 D=\min\{2v_F(\Tr z_1-\Tr z_2)-1,\,
           2v_F(Nz_1-Nz_2)-2\},
\]
with the trace and norm in each quadratic field. For
\(a\le b\le m\) the two ordinary characters at grade \(b\)
intertwine exactly when \(D\ge m+1-b\). Indeed an intersection
of the two coefficient cosets after conjugation gives a common
element whose rescaling differs from each \(z_i\) in the
respective chain grade at least \(1+(m+1-b)\). Its trace and
determinant then agree with those of \(z_i\) to chain grades
at least \(1+(m+1-b)\) and \(2+(m+1-b)\), respectively,
by the entry ideals. Conversely put the two companion matrices
on the same chain. The last column differences have grades
at least \(1+D\), giving agreement of the ordinary characters.

If \(D<a\), twice the distance is consequently \(m-D\),
including the separated case \(D=0\). Under tame restriction
of ramification index \(r\), Proposition~\ref{prop:tamelabel}
allows the same coefficients. Put \(a'=(rm+1)/2\).
The new uniformizers are the old ones times a common scalar
of new valuation \(a'-ra=(1-r)/2\), so \(D'=rD<a'\).
Thus the distance scales by \(r\).
If \(D\ge a\), use the same coefficient for both compact
presentations already downstairs. Indeed the ordinary characters
agree at grade \(a\), and substitution in \(x+y z_i\) changes
a nonzero multiplication matrix by relative grade at least
\(a\), by the opposite valuation parities. The extended groups
coincide. Restricting both labels to the first field, twice
the distance is the Swan of their quotient, zero for a tame
quotient, by the intertwining argument above. It is at most
\(a-1\). On lifting at this common coefficient, the permutation
signs cancel and the quotient pulls back by norm, so its Swan
scales by \(r\) and remains \(<a'\). This proves the asserted
scaling in both cases by the formula \(m+2x\).

Take a common finite tame extension on which both parameters
are induced from quadratic fields, using the cubic restriction
in Proposition~\ref{prop:tamelabel} for each primitive input.
Wild irreducibility persists, so the inducing fields remain
quadratic. Lemma~\ref{lem:two-dihedral} gives the pair comparison
there, taking the second input dual. The common-inertia
correction agrees by unramified twist compatibility and
injectivity of the standard correspondence. The arithmetic
Swan scales by the same \(r\), so division proves the conductor
comparison downstairs. This gives \(S(T,T)=m\) and
\eqref{calc:251a} without descent of any root number.
\end{proof}

\subsection{Parity and the derived quadratic approximation}

\begin{proposition}[Oddness of the arithmetic minimum in the even row]\label{calcs:E1.12}
For every arithmetic class in the even row of
Proposition~\ref{calcs:E1.2}, the minimum rank-two tensor Swan is
\begin{equation}\label{calc:252a}
 M_Y=2m+u_Y,\qquad 0<u_Y<2m,\qquad u_Y\text{ odd}.
\end{equation}
Thus an odd detector exists over the original field, and
\eqref{calc:249a} gives its full locus. The conclusion
uses rank-two pair conductors and the ramification
filtration, without a rank-four correspondence.
\end{proposition}
\begin{proof}
We prove existence over the original field as required
in \eqref{calc:244a} even if a given inducing
field fails the test in \eqref{calc:242a}.

Choose a minimizing rank-two \(T\). Take \(r\) to be
the last upper index at which \(Y,T\) have disjoint
constituents, and set \(N=W_F^r,\ H=W_F^{r+}\).
Then \(0<r<m/2\), by wild irreducibility, the unequal
ranks and the strict improvement in Proposition~\ref{calcs:E1.2}. Equivalently,
on \(H\) one has \(Y|_H\simeq2T|_H\), while on \(N\)
there is no common constituent. Work in a common finite
quotient on inertia, enlarging it for any finitely many
auxiliary representations. This does not change the
indices. In particular, for all upper indices beyond
\(r\), the normalized restrictions agree.
The integral in \eqref{calc:249a} gives
\begin{equation}\label{calc:252b}
\fitmath{.86\linewidth}{M_Y-2m=2\int_0^r
                     \dim\End_{W_F^x}(T)\,dx>0 ,}
\end{equation}
using \(S(T,T)=m\). Also \(M_Y<4m\). It remains to prove
oddness. The three possibilities on \(H\) are exhaustive.

\proofstep{1}{Tensor factorization from irreducible restriction}\hypertarget{proofstep:5378645}{} 

If \(T|_H\) is irreducible, the two-dimensional space
\(R=\Hom_H(T,Y)\) is a Weil representation,
with evaluation \(T\otimes R\simeq Y\). In particular
\(R\) is wild-irreducible. It is trivial on \(H\)
and has no \(N\)-invariants by disjointness, so has
slope \(r\). If \(r\) were integral, the scalar argument in the proof of Proposition~\ref{calcs:E1.2} would give a character \(\xi\) of slope \(r\)
with \(R\xi^{-1}\) trivial on \(N\). Then \(T\xi\)
has the same restriction as \(T\) on \(H\) and its
normalized restriction agrees with that of \(Y\)
already on \(N\). This strictly lowers the pair Swan,
since the finite filtration is constant on an interval
ending at the jump. Hence \(2r\) is odd, and \eqref{calc:252b}
gives \(M_Y=2m+2r\).

\proofstep{2}{Quadratic induction from distinct restriction characters}\hypertarget{proofstep:5379414}{} 

If \(T|_H\) is a sum of distinct characters, the
stabilizer of one of them has index two and gives
a ramified quadratic \(P/F\) since wild inertia is
transitive on them. Taking the corresponding isotypic
spaces in \(T,Y\) gives
\begin{equation*}
\fitmath{.987\linewidth}{T=\Ind_{P/F}\chi,\qquad
         Y=\Ind_{P/F}V .}
\end{equation*}
The rank-two \(R=V\chi^{-1}\) is wild-irreducible
over \(P\) and is trivial on \(H\). Put
\(\rho=\psi_{P/F}^{\rm Herb}(r)\), using the upper
index change, so \(H=W_P^{\rho+}\).
The character \(\chi^\sigma/\chi\) is nontrivial on
\(H\), hence has height \(L=m-2i>\rho\), with \(i\)
the quadratic break. The slope of \(R\) is at most
\(\rho\). It must be nonintegral. Otherwise a scalar
twist over \(P\) lowers it while leaving the other
Mackey summand at slope \(L\), and the modified inducing
character still has height \(m-i\). This contradicts
minimality. Thus
\begin{equation*}
\fitmath{.987\linewidth}{M_Y=4i+\Sw_P R+2L
                   =2m+\Sw_P R}
\end{equation*}
is odd. This argument chooses the quadratic field
from the optimal test, without prescribing an
inducing field of \(Y\) in advance.

\proofstep{3}{Scalar restriction}\hypertarget{proofstep:5380652}{} 

Suppose \(T|_H\) is scalar, with scalar character
\(\lambda\), also that of \(Y\) there. Then \(M_Y=8r\),
since the tensor is trivial on \(H\) with no invariants
on \(N\). If \(M_Y\) were even, \(k=4r\) would be an
integer strictly between \(m\) and \(2m\), by \eqref{calc:252b}.
We use the \(q\) classes of \eqref{calc:251a}, including \(T\).
They all have the same scalar on \(H\), and their
normalized restrictions to \(N\) are pairwise different.
Indeed disjointness from \(T\) beyond \(r\) would
give Swan greater than \(4r\), while a common constituent
on \(N\), once the scalar on \(H\) is fixed, would give
Swan less than \(4r\). The same comparison applies to
each pair.

Here is the sharp upper bound for the number of such
restrictions, allowing arbitrary wild-irreducible
ranks with this same scalar. In the common finite
quotient write \(C=(N/H)^\vee\); the quotient is
elementary abelian. The irreducible \(N\)-representations
above \(\lambda\) form a single orbit under \(C\).
For two of them the full Hom space has conjugation
action trivial on \(H\), and any eigenline gives the
required character twist by Schur's lemma. Let \(C_0\)
be the stabilizer of one, hence of every one.

Wild inertia acts trivially on \(N/H\), by the lower
commutator bound. Its action on those representations
is by the characters
\begin{equation*}
\fitmath{.987\linewidth}{n\longmapsto\lambda(gng^{-1}n^{-1})
                       \qquad(g\text{ in wild inertia}).}
\end{equation*}
Indeed the commutator belongs to \(H\), on which the
action is scalar, and \(\lambda\) is invariant under
the Weil group. These characters generate a subgroup
\(B\) of \(C\). Thus the wild orbits form a torsor under
\(C/(BC_0)\). A wild-irreducible Weil representation
above \(\lambda\) determines one such orbit, which
determines its normalized restriction to \(N\) by
Clifford theory. The orbit is Frobenius fixed. Using
\(T\) for the origin, the Frobenius action on the
torsor is the induced linear action, since it commutes
with twisting up to its action on characters.

There are at most \(q\) fixed points. Indeed for a finite
abelian group the fixed-point count equals the size
of the cokernel of Frobenius minus one. It cannot
increase under an equivariant quotient. On \(C\) it
equals the fixed-point count on \(N/H\) by duality,
at most \(q\) by the last-grade residue embedding of
Proposition~\ref{calcs:E1.2}, applied at this lower jump. This proves the bound.

The \(q\) rank-two classes therefore exhaust the possible
normalized restrictions, including that of \(Y\).
One must agree with \(Y\) on \(N\) after normalization,
contrary to minimality. This excludes every even value
and finishes \eqref{calc:252a}.

In particular \eqref{calc:249a} now gives the full set of odd
detectors for every \(Y\), without descending a prescribed test. The proof uses
rank-two local pair conductors and the ramification
filtration. It does not use a comparison for a rank-four
parameter.
\end{proof}

\begin{proposition}[Arithmetic classes at a fixed minimizing test]\label{calcs:E1.13}
Fix a rank-two \(T\) of odd Swan \(m>1\) and odd
\(0<u<2m\). If
\(T=\Ind_{P/F}\chi\), with quadratic
break \(i\) and \(L=m-2i\), the wild-irreducible
quartics satisfying \(S(Y,T)=2m+u\) are exactly as follows.
For \(u<2L\), they are
\(Y=\Ind_{P/F}(\chi R)\), bijectively
parametrized by irreducible rank-two \(R\) over \(P\)
of Swan \(u\). For \(u>2L\), they are the two
extensions of \(\chi Z\) for each irreducible odd
quartic \(Z\) over \(P\) of Swan \(2L+u\) with
\(Z^\sigma\simeq Z(\chi/\chi^\sigma)\).
For a primitive test, the same classification applies
over its tame cubic, retaining precisely the data invariant
over the normal closure and their stated extension choices.
No further even-row recursion is required for this arithmetic
classification; compact labels and signed comparisons remain
to be recovered.
\end{proposition}
\begin{proof}
Fix a rank-two parameter \(T\) of odd Swan \(m>1\),
and an odd \(u\) with \(0<u<2m\). We classify the
wild-irreducible quartics \(Y\) of Swan \(2m\) satisfying
\begin{equation}\label{calc:253a}
\fitmath{.86\linewidth}{S(Y,T)=2m+u .}
\end{equation}
Every arithmetic class in the even row occurs for some
such choice, by \eqref{calc:252a}. Conversely \eqref{calc:249a} makes this
single equality sufficient for minimality at \(T\).
For a compact source use \(u\) from \eqref{calc:247b} and the
parameter of the approximant of \eqref{calc:248a}. This fixes every
conductor required of a proposed arithmetic class.

\proofstep{1}{An induced minimizing test}\hypertarget{proofstep:5385266}{} 

Write \(T=\Ind_{P/F}\chi\), where \(i\)
is the quadratic break, \(h=m-i=\Sw_P\chi\)
and \(L=m-2i>0\). Fix one inducing character and
write \(\sigma\) for conjugation. Put \(Z=Y|_{W_P}\chi^{-1}\).
The exact possibilities are as follows.

\noindent\(\bullet\)\enspace If \(u<2L\), there is a bijection from all irreducible
  rank-two \(R\) over \(P\) of odd Swan \(u\) given by
\begin{equation}\label{calc:253b}
\fitmath{.86\linewidth}{{\qquad Y=\Ind_{P/F}(\chi R),
         \qquad Z=R\oplus R^\sigma(\chi^\sigma/\chi).\qquad}}
\end{equation}
In particular each scalar-twisted or rank-two factor
  of \(Y\) can be calculated by induction from rank two
  over \(P\).

\noindent\(\bullet\)\enspace If \(u>2L\), take exactly the irreducible rank-four
  \(Z\) over \(P\) of odd Swan \(2L+u\) satisfying
\begin{equation}\label{calc:253c}
\fitmath{.86\linewidth}{{\qquad Z^\sigma\simeq Z(\chi/\chi^\sigma),
           \qquad Y|_{W_P}=\chi Z .\qquad}}
\end{equation}
Each such \(Z\) gives both extensions of \(\chi Z\)
  to \(W_F\), differing by \(\kappa_{P/F}\).
  The condition on \(Z\) may equivalently be imposed
  on the corresponding odd compact class from Proposition~\ref{calcs:D6.1}.

Here are the necessity and sufficiency arguments.
Induction gives \(\Sw_P Z=2L+u\).
If the restriction is reducible its two rank-two
summands before twisting are conjugate and irreducible.
After twisting, if one slope is less than \(L\) the
other is \(L\), since the twisting ratio has exact
height \(L\). If both slopes are at least \(L\), they
are equal, and their total Swan is even. Thus exactly
one slope is smaller, necessarily \(u/2\). This proves
necessity and the intrinsic recovery of \(R\) in \eqref{calc:253b}.
If the restriction is irreducible, \eqref{calc:241d} gives
\((2L+u)/4\ge L\), so \(u>2L\). Its conjugation law
is precisely \eqref{calc:253c}. The boundary is impossible by parity.

Conversely in \eqref{calc:253b} the two inducing blocks are distinct
even on wild inertia of \(P\), by the two different
slopes after twisting. Both are wild-irreducible, so
induction is wild-irreducible as well. Its Swan is
\(2i+2h=2m\), and the two summands give \eqref{calc:253a}.
In \eqref{calc:253c}, \(Z\) is wild-irreducible by odd Swan.
Invariance of \(\chi Z\) is sufficient for extension
over the cyclic quotient. An intertwiner for a lift
of \(\sigma\) can be scaled to have the prescribed
square by Schur's lemma, with the two choices giving
the two distinct extensions. Both are wild-irreducible.
The slope \((2L+u)/4<h\) gives slope \(h\) after
multiplication by \(\chi\), hence \(m/2\) over \(F\).
Projection gives \eqref{calc:253a}. Finally the bijection of Proposition~\ref{calcs:D6.1} commutes with
field conjugation and character twists by uniqueness
of its signed comparisons, using the invariant trace
additive character. This proves the compact formulation
of the condition without constructing a compact extension.

At the marked test the individual arithmetic phase is
given by \eqref{calc:241b} in both cases.
\begin{equation}\label{calc:253d}
\fitmath{.86\linewidth}{w_F(Y\otimes T^\vee,\psi_F)=
 \begin{cases}
   w_P(R,\psi_P)\,w_P(R^\sigma(\chi^\sigma/\chi),\psi_P),
                                      &u<2L,\\
   w_P(Z,\psi_P),                      &u>2L .
 \end{cases}}
\end{equation}
More generally for any inducing character \(\xi\) on
this same \(P\), replace \(Z\) by \(Z(\chi/\xi)\) in
this formula, including both summands of \eqref{calc:253b}.
These are all given by rank two or Proposition~\ref{calcs:D6.1}. In \eqref{calc:253c}
neither the determinant nor any induced test from
this fixed \(P\) distinguishes the two extensions. This
ambiguity differs from the unramified quadratic sign
separated by \eqref{calc:252a}. The difference is forced by
\(\kappa_{P/F}|_{W_P}=1\).

\proofstep{2}{A primitive minimizing test}\hypertarget{proofstep:5389142}{} Suppose now that the minimizing test \(T\) is primitive. 

Take the tame cubic \(K/F\) of Proposition~\ref{calcs:D1.52} and write
\(t=e(K/F)\). We use \eqref{calc:253b} or \eqref{calc:253c} over \(K\) with
\(tm,tu\) and \(i=tm/3\). Thus the split is at
\(u=2m/3\), with equality again impossible. For each
result \(Y_K\), let \(J\) be the normal closure of
\(K/F\). Retain it exactly when \(Y_K|_{W_J}\) is
invariant under \(\Gal(J/F)\). Over a
cyclic cubic take the three extensions. In the
non-Galois case there is exactly one extension to \(F\)
with the specified restriction to \(K\). Indeed the
argument in \eqref{calc:244a} applies verbatim to wild-irreducible
rank four. The quadratic ambiguity over the ground
field is removed by prescribing the restriction to
\(K\), since the sign of \(S_3\) is nontrivial on
\(\Gal(J/K)\). Equivalently the only
character of \(S_3\) trivial there is the identity.
All the restrictions stay irreducible by wild
irreducibility. The Swan of the pair scales by \(t\)
under tame restriction, proving necessity and
sufficiency over \(F\).

Thus, with a marked test, the arithmetic classification
requires only rank two or one use of the odd quartic
construction, followed when needed by finite extension
data. No recursive even-row step is required. The
remaining comparison must still recover the labels
from a compact quartic, resolve the extension choices
and prove the signed comparisons.
\end{proof}

\begin{proposition}[An exact derived quadratic coefficient]\label{calcs:E1.14}
Fix a maximizing quadratic \(f\) for the even quartic
coefficient, with \(E=F[z]\), \(f(z)=0\), and
\(a=(m+1)/2\). The construction of \eqref{calc:254a}
gives mutually inverse correspondences on characteristic
polynomials with the mark \(f,z\): the quartic polynomial
\[
 \Phi(X)=f(X)^2-\varpi B(X)f(X)-\varpi^2A(X)
\]
corresponds to
\(L=E[Y]/(Y^2-B(z)Y-A(z))\) and the odd-level
coefficient \(G=\varpi^{1-a}Y/z\), with
\(v_LG=-u\). The normalized derived coefficient is
exactly \(G\) by the full trace identity
\eqref{calc:254b}. This is a correspondence of marked
coefficients; it does not identify the arithmetic inducing
field with the compact approximating field.
\end{proposition}
\begin{proof}
We work in mixed characteristic, using polynomials and trace pairings.
Fix the maximizing polynomial \(f\) of \eqref{calc:247a}, or any
monic quadratic realizing the same maximum. It is
Eisenstein by \eqref{calc:247a}. Keep \(a=(m+1)/2\),
\(b=\varpi^a\beta,\ E=F[z],\ f(z)=0\). Put
\begin{equation*}
\fitmath{.987\linewidth}{y=f(b)/\varpi,\quad v_D y=\delta,\quad
       u=2m-\delta,\qquad j=(u+1)/2 .}
\end{equation*}
We use \(1,b,y,by\) for the basis. Its weights
\(0,2,\delta,\delta+2\) are distinct modulo four. Write
\(y^2=A(b)+B(b)y,\qquad \deg A,\deg B\le1 .\)
The letter \(A\) here denotes a polynomial. The valuation
basis gives
\begin{equation*}
\fitmath{.987\linewidth}{v_E A(z)=\delta,\qquad
            v_E B(z)\ge(\delta+1)/2 .}
\end{equation*}
Indeed the \(A\) and \(B\) terms have opposite parities
of \(D\)-order. There is an exact correspondence
\begin{equation}\label{calc:254a}
\fitmath{.86\linewidth}{{\begin{aligned}
 \Phi(X)&= f(X)^2-\varpi B(X) f(X)-\varpi^2 A(X),\\
 L&=E[Y]/(Y^2-B(z)Y-A(z)),\\
 G&=\varpi^{1-a}Y/z\in L,\qquad v_L G=-u .
 \end{aligned}}}
\end{equation}
Here \(\Phi\) is the monic minimal polynomial of \(b\)
and \(G\) is an odd-level quadratic coefficient over \(E\).
In particular \(L/E\) is totally ramified by the odd
valuation of \(A(z)\) and the bound on \(B(z)\).

Conversely take any ramified quadratic \(L/E\) with
a coefficient \(G\) of order \(-u\). The element
\(Y=z\varpi^{a-1}G\) has order \(\delta\).
Its quadratic equation gives \(A(z),B(z)\) as above,
with the same bounds by the norm and trace, and unique
affine lifts \(A,B\). Every root \(b\) of the displayed
\(\Phi\) has \(F\)-valuation \(1/2\). Indeed if
\(v_F b<1/2\), \(f(b)\) has valuation \(2v_Fb\).
For an affine polynomial \(C\) one has
\(v_F C(b)\ge v_E C(z)/2+\min(0,v_F b-1/2).\)
Thus both other terms have strictly higher order than
\(f(b)^2\). If \(v_Fb>1/2\), \(f(b)\) has valuation
one and again its square alone has least order.
At \(v_F b=1/2\) the affine valuations are exact.
The quadratic equation for \(f(b)/\varpi\) now gives
\(v_F(f(b)/\varpi)=\delta/4\). Hence \(F[b]\) is
totally ramified of degree four, \(\Phi\) is irreducible,
and \(f\) is maximizing by the parity argument of \eqref{calc:247a}.
The commutator calculation there gives critical exponent
\(-u\), so the stratum is simple. These operations invert
each other on characteristic polynomials with the marked
\(f,z\).

\proofstep{1}{Critical exponent and valuation recursion}\hypertarget{proofstep:5393999}{}  Here is a direct check of the numerical input for both ranges of \(u\). Let \(\mathfrak A,\frP\) be the period-four chain order and radical. If \(X\in\mathfrak A\) and \([b,X]\in\frP^{3+\delta}\), then \([f(b)/\varpi,X]\in\frP^{1+\delta}\) by \(v_D b=2,\ v_D(\Tr z)\ge4\). The diagonal values of \(X\) on the four residue lines agree since \(y=f(b)/\varpi\) shifts them by the odd number \(\delta\). Thus \(X\) belongs to \(\OO_D+\frP\). Conversely the projection onto \(E\) along \(EY\) has unequal diagonal values, commutes with \(M_z\), and commutes with \(b\) modulo \(\frP^{2+\delta}\) by the two columns below. This gives \(k_0(\beta)=2+\delta-4a=-u\) exactly. The same argument with the two-step shift on each parity gives the minimal quadratic approximation, with critical exponent \(-2m\). In particular the first recursive depth is \(j=(u+1)/2\). For \eqref{calc:255a} one has \(j+\delta\ge m+1,\ 2j+\delta=2m+1\), including equality in the first inequality when \(\delta=1\). These bounds permit removal of the inverse only in the indicated correction of grade \(j+\delta\), not on an arbitrary ordinary increment. The orbit argument and the two-column trace calculation are independent of separability of the quartic generator.

\proofstep{2}{Exact trace normalization}\hypertarget{proofstep:5395360}{} 

Identify \(L\) with \(D\) as filtered \(F\)-spaces by
the map \(\ell\) sending \(1,z,Y,zY\) to \(1,b,y,by\).
Write \(M_x\) for multiplication in \(L\) and
\(\widetilde M_x\) for multiplication by \(\ell x\)
in \(D\), in this identification. Write \(\gamma=\varpi^{-a}M_z\)
and denote the matrix of \(\beta\) still by \(\beta\).
On \(E\) use the additive character
\begin{equation*}
\fitmath{.987\linewidth}{\psi_E^\circ(x)
              =\psi_F\Tr_{E/F}(zx/f'(z)).}
\end{equation*}
Its conductor exponent is one since \(f'(z)\)
generates the different. For \(X\in\End_E(L)\)
one has the exact identity
\begin{equation}\label{calc:254b}
\fitmath{.86\linewidth}{{\tr_F((\beta-\gamma)X)
   =\Tr_{E/F}\big((z/f'(z))
                       \tr_E(M_G X)\big).
       }}
\end{equation}
Here the lower-case traces are matrix traces. In particular
the normalized derived coefficient is exactly \(G\).

To check it, let \(e_{12}\) on \(E\) in basis \(1,z\)
send \(z\) to \(1\) and \(1\) to zero. The difference
between the two multiplication operators for \(b,z\)
on the four basis vectors has columns
\(0,\varpi y,0,\varpi y^2\). Thus
\(\beta-\gamma=\varpi^{1-a}M_Y\diag(e_{12},e_{12})\).
For \(c=c_0+c_1z\),
\(\tr_F(e_{12}M_c)=c_1 =\Tr_{E/F}(c/f'(z))\).
Cyclicity gives \eqref{calc:254b}. This computes the full
coefficient, even for \(\delta<j\), where agreement
only on the first derived grade would lose ordinary
digits.
\end{proof}

\begin{lemma}[Column approximation and the recursive character]\label{calcs:E1.15}\label{calc:255dx}
In the marked filtered model of \eqref{calc:254a}, a
matrix of grade \(v\) commuting with \(Z=M_z\)
modulo \(\frP^{v+2+h}\) agrees with an
\(E\)-linear matrix modulo \(\frP^{v+h}\).
For the recursive character \(\Phi\) whose field restriction
is \eqref{calc:255a}, if \(X_B\in\frP_B^j\)
and \(X-X_B\) has grade at least \(j+\delta\),
then
\begin{equation}\label{eq:calculation-85}
\fitmath{.86\linewidth}{\Phi(1+X)=\psi_F(\tr(\beta X))\,
  \chi_E(\det_E(1+X_B))\psi_F(-\tr(\gamma X_B)).}
\end{equation}
The last two factors together are invariant under chain
translations in \(B^\times\).
\end{lemma}
\begin{proof}
Use \(B=\End_E(L)\), \(\frP_B^t=B\cap\frP^t\),
\(Z=M_z\) and \(j=(u+1)/2\) in \eqref{calc:254a}.
Write \(\chi_E\) for the mark label, ordinary on \(U_E^a\)
at \(\varpi^{-a}z\) for the raw trace, \(2a=m+1\).
We specify the recursive character on the whole group
\(H=(1+\frP_B^j)(1+\frP^{m+1})\) before restricting to field units.
The two prescriptions of the defining sequence
\cite[Chapter~3]{BK} are
\[
\begin{aligned}
 \Phi(1+U)&=\chi_E(\det_E(1+U))\,
     \psi_F(\tr_F((\beta-\gamma)U)) &&(U\in\frP_B^j),\\
 \Phi(1+V)&=\psi_F(\tr_F(\beta V)) &&(V\in\frP^{m+1}).
\end{aligned}
\]
These are characters since \(2j-u=1\) and \(2(m+1)>2m\).
On the intersection, \(U\) sends the initial lattice into
its \(\pp_E^a\)-multiple. Thus \(\tr_E U\in\pp_E^a\)
and \(\det_E U\in\pp_E^{2a}\). The latter contributes
nothing since \(2a-m=1\), so the determinant character gives
exactly \(\psi_F(\tr_F(\gamma U))\).
The first group fixes the second character since
\([\beta,U]=[\beta-\gamma,U]\) has grade at least \(j-u\)
and \(m+1+j-u=m+2-j>0\). Thus the laws define a
character on \(H\) without using its intertwining.

\proofstep{1}{Approximation on the chain}\hypertarget{proofstep:5398224}{}  If a matrix \(A\) of grade \(v\) commutes with \(Z\) modulo \(\frP^{v+2+h}\), it agrees with an \(E\)-linear matrix modulo \(\frP^{v+h}\). Prescribe its columns on \(1,Y\) in \eqref{calc:254a} and extend \(E\)-linearly. The other two columns are correct to the required precision by the commutator, and the four weights are distinct modulo four. The two columns in \eqref{calc:254b} give \(Z-b\in\frP^{2+\delta}\),
so multiplication by any element of \(D\) is \(E\)-linear to
relative precision \(\delta\). Write \(i_E\) for the break of
\(E/F\). An \(E\)-linear endomorphism of grade \(v\) has
\(E\)-trace of order at least \(\lceil v/2\rceil\) by the two
diagonal entries. Since the different has exponent \(i_E+1\),
the ground trace has valuation at least \(\lceil(v+2i_E)/4\rceil\).

On \(H\), write \(1+X\) with \(X\equiv X_B\bmod\frP^{m+1}\) and \(X_B\in\frP_B^j\). The exact ordinary increment after factoring off \(1+X_B\) is \((X-X_B)(1+X_B)^{-1}\). When \(X-X_B\) has grade at least \(j+\delta\), the denominator may be dropped since \(2j+\delta=2m+1\). The two prescriptions now give \eqref{eq:calculation-85}.
We use \eqref{eq:calculation-85} on \(\frP_B^j\) and with this stronger error bound, and use the original ordinary law on \(1+\frP^{m+1}\).
The last two factors of \eqref{eq:calculation-85} together are conjugation-invariant under chain translations in \(B^\times\).
\end{proof}

\section{The inducing field and the compact construction at a fixed mark}\runningguide{Part \thepart\quad\S\thesection\qquad The inducing field and the compact construction at a fixed mark}

\subsection{Restriction to the quadratic inducing field}

Suppose first $T_0=\Ind_{P/F}\chi$ with $P/F$ quadratic ramified,
of least break $i$. Put $\sigma\in\Gal(P/F)$
nontrivial, $L=m-2i$, and $\kappa=\chi^\sigma/\chi$.
Then $\Sw_P\chi=m-i$ and $\Sw_P\kappa=L>0$.

\begin{proposition}\label{prop:fixedP}
At the fixed mark write $Z=Y|_{W_P}\chi^{-1}$.
For $u<2L$ one has, uniquely with this choice of $\chi$,
\[
         Y=\Ind_{P/F}(\chi R),\qquad
         Z=R\oplus R^\sigma\kappa,\qquad \Sw_P R=u ,
\]
with $R$ irreducible of dimension two. For $u>2L$ the datum
is an irreducible quartic $Z$ of odd Swan $2L+u$,
$Z^\sigma\simeq Z\kappa^{-1}$, together with one of the two
extensions of $\chi Z$. These alternatives exhaust the fixed mark.
\end{proposition}
\begin{proof}
By projection and induction,
$Y\otimes T_0^\vee=\Ind_{P/F}Z$ and
$\Sw_P Z=2m+u-4i=2L+u$.
Apply Proposition~\ref{calcs:E1.13} with $T=T_0$.
In the induced case restriction followed by twisting gives
$R\oplus R^\sigma\kappa$. Its slopes are $u/2<L$ and $L$,
so the smaller summand recovers $R$ uniquely. In the other
case $(\chi Z)^\sigma\simeq\chi Z$ is precisely the displayed
conjugation condition. The two extensions differ by the
nontrivial character of $\Gal(P/F)$.
\end{proof}

This extension ambiguity is ramified. It is separate from the
unramified sign discussed in the introduction. For a primitive
$T_0$ take the tame cubic step which makes it imprimitive and put
$d=e(K/F)$ for this step. The values of $m,u,i$ upstairs are
$dm,du,dm/3$ respectively by Proposition~\ref{calcs:E1.13}. Thus the cut is
$u=2m/3$. Both $2L$ and $2m/3$, when integral, are even.
The cubic step need not be normal.

\subsection{The compact construction at a fixed mark}

\begin{lemma}[Descent at a fixed ordinary presentation]
\label{lem:marked-presentation-descent}
Let \(F/\mathbf Q_2\) be finite, let \(m,u\) be odd with
\(1<m\le u<2m\), and fix a minimizing quadratic test with its
full ordinary presentation and a central character \(\omega\).
\begin{enumerate}
\item Let \(K/F\) be a tame Galois extension of odd degree
prime to \(|k_F|-1\), or a cyclic tame cubic.
Let \(r=e(K/F)\), with compatible
uniformizers \(\varpi_K^r=\varpi_F\).
The embedded coefficient and full norm labels give a bijection
between marked compact classes over \(F\) of centre \(\omega\)
and invariant marked compact classes over \(K\) of indices
\(rm,ru\), with the restricted ground test and centre
\(\omega\circ N_{K/F}\).
\item Let \(J/F\) be nonnormal tame cubic, with normal closure
\(C=JF_2\). Suppose a marked upper compact class over \(J\),
of centre \(\omega\circ N_{J/F}\), has the presentation-independent
lift to \(C\) with unsigned quartic norm label and genuine quadratic
mark. If this lift is
\(\Gal(C/F)\)-invariant, the class descends uniquely
at the prescribed ground mark and centre.
The field-character descent also applies to the lower relative
construction once its ground quartic field is obtained, with the
prescribed relative centre and known unramified valuation correction.
\end{enumerate}
\end{lemma}
\begin{proof}
Put \(j=(u+1)/2\) and, in (1),
\(n=[K:F]=rf\), where \(f\) is the residue degree.
The inverse first averages the two affine coefficients in the
unscaled presentation \(y^2=A(b)+B(b)y\), then descends the full
field label. We prove that lift and descent are mutually inverse.
No comparison with a quartic Weil parameter enters the argument.

For (1) we need only Steps~1 and~2 of
Proposition~\ref{calcs:F5.2}. They give the lifted recursive
character and the two changes of presentation directly by
norms. The quadratic label is the restriction by
Proposition~\ref{prop:tamelabel}, since the permutation
determinant of an odd Galois extension is trivial.
In the cyclic cubic case the centre prescribes the label on
the ground residue units, whose norm pullback equals the given
centre on the lifted residue units. This works also when
cubing on \(k_F^\times\) has a kernel.

Write \(j_K=(ru+1)/2\). Normalize an invariant upper class
at the fixed full mark by Proposition~\ref{calcs:F5.1}. In the
unscaled basis Galois conjugation acts on the coefficients
of \(A,B\). The same calculation compares the class with
each conjugate and puts every companion-matrix difference
in grade at least \(1-j_K\), including the last possible
arrow. The last column is affine in \(A,B\), so averaging
preserves this bound. Division by \(n\) is by a unit.
The leading term of \(A\) and the required bound for \(B\)
are preserved; dividing their weights by \(r\) gives the
ground presentation of \eqref{calc:254a}. At this coefficient the
recursive character is unchanged. Steps~1--3 of
Proposition~\ref{calcs:E2.1} therefore realize the given
class at the averaged coefficient. Its full field label
\(\lambda_K\) is invariant by fixed-coefficient intertwining,
or the generating probes of Proposition~\ref{calcs:E4.2}.

Let \(D/F\) be the resulting totally ramified quartic field.
On \(U_D^1\) put
\(\lambda(x)=\lambda_K(x)^{1/n}\), taking the unique root
among the two-primary values. Invariance gives
\(\lambda_K=\lambda\circ N_{DK/D}\) on principal units.
We use \(\omega\) on residue lifts and extend with this central
restriction to \(D^\times\). The quotient upstairs is then
unramified of order dividing four. Changing the ground
extension by such an unramified character changes its norm
lift by its \(f\)-th power. Since \(f\) is odd, exactly one
extension gives \(\lambda_K\).
The recursive law descends on embedded increments:
\(rj\ge j_K\), and both prescriptions there are the
\(n\)-th powers by the trace and norm calculation.
Odd powering is injective on the principal values.

\smallskip
\noindent\emph{Change of quartic coefficient and the norm.}
We give the comparison also for an unramified quadratic
and a nonnormal tame cubic, whenever the lifted prescriptions
use the unsigned quartic norm and the genuine mark with norm
label on principal units. The calculation concerns the fixed
ordinary mark only. Write \(K\) for the lifting field and
\(r\) for its ramification index. Work in a normal closure
with the same ramification index, as is the case for these
extensions. Use the unscaled bases throughout.

Compare two presentations of the same class with this full
mark. Write \(D_i=F[b_i]\), \(y_i=f(b_i)/\varpi\) and
\(\beta_i=\varpi^{-a}b_i\), \(i=1,2\), in the common
companion coordinates. Steps~4--5 of the proof of
Proposition~\ref{calcs:F5.1} give
\(\beta_2-\beta_1\in\frP^{1-j}\).
Put \(\delta=2m-u\), so \(2j+\delta=2m+1\).
The two recursive characters agree on
\(H=U_{\mathcal B}^j U^{m+1}\),
where \(\mathcal B\) is the common algebra of \(E\)-linear
matrices in these coordinates, by \eqref{eq:calculation-85}.
Their intertwining group and extended representation agree by
Proposition~\ref{calcs:E2.1}. The corrected grade-\(m\)
operators agree since \(m\ge j\). Consequently, whenever
\(d_i\in D_i^\times\) and \(d_2d_1^{-1}\in H\), one has
\[
 \lambda_2(d_2)/\lambda_1(d_1)=\Phi(d_2d_1^{-1}).
\]
This follows from the scalar action on \(H\) and, in odd
valuation, from the same weight line in \eqref{calc:257a}.

Match nonzero elements \(x_i\) by their four coordinates in
\(1,b_i,y_i,b_i y_i\). Over the ground field one has
\[
 x_2x_1^{-1}=1+X,\qquad X\in\frP^j,\qquad
 X\equiv V\pmod{\frP^{j+\delta}},\quad V\in\frP_{\mathcal B}^j .
\]
Indeed \(Q=b_2-b_1\) has grade at least \(2+\delta+j\).
In \(y_2-y_1\) the expression
\((ZQ+QZ-(\Tr z)Q)/\varpi\) commutes with \(Z=M_z\)
by the quadratic equation. It has grade at least
\(\delta+j\), with error of grade at least \(2\delta+j\)
since \(b_i-Z\) has grade \(2+\delta\) or higher.
Multiplying by \(b_i\) gives the same relative estimates
for the fourth basis vector. The four weights are distinct
modulo four. Division by \(x_1\) preserves the relative
estimate by \eqref{calc:255b}. Over \(K\) these bounds
hold with grades multiplied by \(r\), since \(r\) is odd.
In particular \(rj\ge j_K=(ru+1)/2\), and the two lifted
recursive laws again agree, since \(r(1-j)\ge1-j_K\).

Take matched \(x_i\) over \(K\). Write \(d_i=N_{D_iK/D_i}x_i\)
and \(d_2d_1^{-1}=1+X_0\). Order the embeddings \(\sigma\)
of \(K/F\) in the normal closure. Then
\[
 1+X_0=\prod_\sigma(1+\operatorname{Ad}(p_\sigma)X^\sigma),
 \qquad p_\sigma=\prod_{\tau<\sigma}x_1^\tau .
\]
Replace \(p_\sigma\) by its multiplication matrix
\(q_\sigma\) in the first derived field, using
\eqref{calc:255b}, and define
\[
 1+V_* = \prod_\sigma (1+\operatorname{Ad}(q_\sigma)V^\sigma).
\]
Each replacement in the factors has error of grade at least
\(r(j+\delta)\). The partial products used for conjugation
translate the lattice chain. Thus \(X_0\) has ground grade
at least \(j\) and agrees with \(V_*\) through grades
below \(r(j+\delta)\). Choose a ground \(V_0\in\frP_{\mathcal B}^j\)
approximating \(X_0\) to grade \(j+\delta\) by extending
the columns on \(1,Y\) \(E\)-linearly. Hence \(1+X_0\in H\).
We do not need \(V_*\) to be defined over the ground field.

Write \(\tr\) for matrix trace on the four coordinates.
Modulo the maximal ideal of the normal closure,
\[
 \tr(\beta_1 X_0-\gamma V_*)\equiv
 \Tr_{K/F}\big(\tr(\beta_1 X-\gamma V)\big).
\]
For the linear terms, the partial products commute with
\(\beta_1\), respectively \(\gamma\).
In each term of degree at least two the error in replacing
the factors has grade at least \(r(2j+\delta)>2rm\).
The remaining difference pairs the product with
\(\beta_1-\gamma\), of grade at least \(-ru\), and
\(2j>u\). This proves the congruence in the given order.

Finally \(\det_E(1+V_*)=N_{EK/E}\det_{EK}(1+V)\), with
determinants taken after scalar extension. The quotient
\[
 D_0=\det_E(1+V_0)/\det_E(1+V_*)
\]
belongs to \(U_E^a\) since \(j+\delta\ge m+1=2a\).
Moreover \(D_0-1\equiv\tr_E(V_0-V_*)\) modulo grade
\(r(2j+\delta)\) in the quartic grading, by expanding the
inverse and the determinant. Since \(2j+\delta-2m=1\), multiplication by the
quadratic coefficient and trace therefore give
\[
 \tr(\gamma(V_0-V_*))\equiv
 \Tr_{E/F}\big(\varpi^{-a}z(D_0-1)\big)
\]
modulo the maximal ideal of the normal closure. Here we use
the scalar extension of the trace map on the left. Substitute
this ground representative in the trace congruence first.
Both sides now lie in \(F\), where the modulus cuts out
\(\pp_F\). The ordinary value \(\chi_E(D_0)\) thus cancels
the change from \(V_*\) to \(V_0\) in the negative
\(\gamma\)-trace.
Applying \eqref{eq:calculation-85} gives
\[
 \frac{\lambda_2(Nx_2)}{\lambda_1(Nx_1)}
   =\Phi(1+X_0)=\Phi_K(1+X).
\]
The first lifted extended representation therefore has the
prescribed second label on every element of \(D_2K\) by
\eqref{calc:257a}, including in odd valuation. This proves
independence without cancelling a power of a character.

For injectivity in (1), equality of the lifted classes gives
the same last-column bound downstairs, since for integral
grades \(h\) one has \(rh\ge1-j_K\) exactly when
\(h\ge1-j\). Realize both ground classes at one coefficient
by Proposition~\ref{calcs:F5.1}. Their norm labels coincide
by the comparison just proved and fixed-coefficient uniqueness.
The quotient is trivial on principal units by odd powering,
on residue units by the centre and on valuations by
\(\gcd(f,4)=1\). This proves both inverse identities in (1).

For (2) use the assumed presentation independence of the
unramified quadratic lift. Start with coefficients over \(J\) and average
over the order-three subgroup of \(\Gal(C/F)\).
The involution fixing \(J\) permutes the three summands, so
the average is over \(F\). The preceding matrix argument
preserves the class over \(J\), since \(C/J\) is unramified.
Presentation independence gives, at this coefficient,
\(\lambda_C=\lambda_J\circ N_{DC/DJ}\), with
\(\lambda_C\) invariant. For \(x\in U_{DJ}^1\), choose a
principal \(z\in DC\) with \(N_{DC/DJ}z=x\). Then
\[
 \lambda_J(x)^3
 =\lambda_C(N_{DC/DF_2}z)
 =\lambda_J(N_{DJ/D}x).
\]
The cube root of the ground restriction therefore descends
the principal character. The prescribed centre fixes
residue units. The remaining quotient is unramified of
order dividing four; because \(J/F\) is totally ramified,
the norm on valuations has factor one, fixing the ground
extension uniquely. The same grade comparison and norm
injectivity prove uniqueness on compact classes.
For the lower relative label its specified unramified
correction is trivial on principal units, so the displayed
identity is unchanged; retain that correction when fixing
the valuation extension. This last assertion concerns only
the character after the ground field has been obtained.
\end{proof}

\begin{proposition}[Inversion at a fixed minimizing test]\label{prop:fixedmark}
Let \(m\ge5\) and \(0<u<2m\) be odd integers, and fix an
irreducible quadratic \(T_0\) of Swan \(m\).
In the mixed dyadic stratum of scalar minimum \(2m\) and
trivial unramified stabilizer, write
\(\mathcal G(T_0,u;\omega)\) and
\(\mathcal A(T_0,u;\omega)\) for the Weil and compact
isomorphism classes of determinant or centre \(\omega\)
for which \(T_0\) is minimizing and
\(S(\,\cdot\,,T_0)=2m+u\); on the compact side use
the rank-two correspondent of \(T_0\).
For every prescribed ordinary presentation \(\mathfrak a\)
of that test, the constructions give maps
\[
 F_{\mathfrak a}:\mathcal G(T_0,u;\omega)
       \longrightarrow\mathcal A(T_0,u;\omega),\qquad
 I_{\mathfrak a}:\mathcal A(T_0,u;\omega)
       \longrightarrow\mathcal G(T_0,u;\omega)
\]
satisfying
\[
 I_{\mathfrak a}F_{\mathfrak a}=\id,
 \qquad F_{\mathfrak a}I_{\mathfrak a}=\id.
\]
They retain the full field character, the centre and the
action on the valuation generator.
\end{proposition}

We construct the compact character in the next section. For an
induced mark the alternatives of Proposition~\ref{prop:fixedP}
lead to the split cases in Chapters~\ref{ch:lower-split}
and~\ref{ch:upper-split} and the irreducible case in
Chapter~\ref{ch:nonsplit}. The latter chapter also treats the
primitive marks. We prove the two inverse identities in
\S\ref{finish:prop:fixedmark}.

\section{The recursive type and its two columns}\label{app:E2}\runningguide{Part \thepart\quad\S\thesection\qquad The recursive type and its two columns}

The coefficient is measured on the lattice chain of the approximating quadratic field. The inverse of a column is taken in the field algebra. This matters when the two columns cease to have equal conductors.

\subsection{Extension of the field character}

\begin{proposition}[The recursive field character and its lower extensions]\label{calcs:E2.1}
For the marked coefficient construction of
\eqref{calc:254a}, with approximant label \(\chi_E\),
the field character at recursive grade \(j=(u+1)/2\)
is exactly \eqref{calc:255a}; its lower values are
character extensions of that fixed restriction.
If \(u<m\), the correction of \eqref{calc:255c}
gives a bijection of full field characters with the
ordinary labels for the odd quadratic coefficient \(G\).
For \(u=m\) it gives a bijection on principal units,
and for \(u>m\) it gives the restrictions on
\(U^{u-m+1}\). In the latter case the remaining
principal extensions on each side form a torsor of size
\(q^{u-m}\); this count neither counts inequivalent
quartic representations nor specifies a matching of the
unassigned extensions.
\end{proposition}
\begin{proof}
Continue with \eqref{calc:254a}, and let \(\chi_E\) be a field label
for the quadratic approximant \(\gamma\), ordinary on
\(U_E^a\) for its coefficient \(\varpi^{-a}z\) and the
raw trace to \(F\). We use the simple character in the
defining sequence obtained from this approximant character.
Write \(\lambda_D\) for its field character on \(U_D^1\).
At the recursive grade \(j=(u+1)/2\) one has
\begin{equation}\label{calc:255a}
\fitmath{.86\linewidth}{{\begin{aligned}
 \lambda_D(1+\ell x)
   &=\chi_E(N_{L/E}(1+x))\,
       \psi_E^\circ(\Tr_{L/E}(Gx))\\
   &\hspace{12mm}\cdot
       \psi_F\big(\tr_F
                  (\beta(\widetilde M_x-M_x))\big),
                    \qquad v_L x\ge j .
 \end{aligned}}}
\end{equation}
All lower values on \(U_D^1\) are the choices of a
character extending this restriction for the fixed
recursive character.

Here are the lattice and recursion details. With the
orders of \eqref{calc:254a},
\begin{equation}\label{calc:255b}
\fitmath{.86\linewidth}{\widetilde M_x-M_x\in
                         \frP^{v_L x+\delta}.}
\end{equation}
For \(z\) this follows from the columns in \eqref{calc:254b}.
For \(Y\) the only column that can differ is the
last, where the discrepancy is that of multiplication
by \(b\) instead of \(z\) on \(A(z)+B(z)Y\), an element
of order \(2\delta\). This gives the same relative
gain. Products give the assertion for \(zY\) and
the valuation basis gives it in general.

Write \(\frP_B^j=\frP^j\cap\End_E L\).
By the defining sequence for simple characters,
\(H^j(\beta)=(1+\frP_B^j)(1+\frP^{m+1})\).
On its first factor the law is \(\chi_E\circ\det_E\)
times the linear trace of \(\beta-\gamma\), and on
its second it is the ordinary law of \(\beta\).
This is the recursive definition in \cite[Chapter~3]{BK}, also used in \S\ref{rev-section-A20}. For the field element
of \eqref{calc:255a} factor the matrix into
\((1+(\widetilde M_x-M_x)(1+M_x)^{-1})(1+M_x).\)
The correction is ordinary since \(j+\delta\ge m+1\).
The inverse in it can be replaced by one in the trace
because \(2j+\delta=2m+1\). The \(E\)-linear trace
is exactly \eqref{calc:254b}. This proves \eqref{calc:255a}.
In \(H^1(\beta)=U_D^1 H^j(\beta)\) the intersection
is \(U_D^j\), giving the extension assertion by the
same defining sequence.

\proofstep{1}{Intertwining and field extensions}\hypertarget{proofstep:5417922}{} 

For \(0<u<2m\), including \(u=m\), we classify the
representations containing the specified recursive character.
We do not assume the existence of a supercuspidal representation
with the prescribed field label.

Write \(U^t=1+\frP^t,\ U_B^t=U^t\cap B^\times,\ B=\End_E L,\ Z=M_z\). Let
\begin{equation*}
\fitmath{.987\linewidth}{H=U_B^j U^{m+1},\quad H^1=U_D^1 H,\quad
 J=D^\times H U^m,\quad J^1=H^1U^m .}
\end{equation*}
Write \(\phi\) for the character on \(H\) defined in the proof
of Lemma~\ref{calcs:E1.15}. We have just checked its field
restriction \eqref{calc:255a}. A positive matrix grade suffices
to kill the ground trace in the additive character.

Both \(D^\times\) and \(U^m\) preserve \(H,\phi\). For \(d=\ell x\in D^\times\), conjugation of \(X_B\in\frP_B^j\) agrees with that by \(M_x\) to grade \(j+\delta\) by \eqref{calc:255b}. This is at least \(m+1\). In the trace against \(\beta\) the denominator of the correction can be discarded since \(2j+\delta=2m+1\). The full trace is unchanged by \(d\), and the normalized determinant and \(\gamma\)-trace are unchanged by \(M_x\). For \(1+T\in U^m\) the correction on \(1+X_B\) is
\([T,X_B](1+T)^{-1}(1+X_B)^{-1}.\)
Removing the first inverse costs grade \(\ge 2m+j\). In the trace of the remaining term, cycle \(T\) to the front. The commutator of \(X_B\) with \((1+X_B)^{-1}\beta\) has grade at least \(j-u\), so \(m+j-u=m+1-j>0\). Preservation on \(U^{m+1}\) follows immediately. Also \(U^m\) preserves any extension to \(H^1\) by a character on \(U_D^1\), by the same calculation with the commuting field element. Their intersection law is exactly \eqref{calc:255a}, so all such extensions exist.

\proofstep{2}{Determining the intertwining group}\hypertarget{proofstep:5420140}{}  We show \(I(\phi)=J\). If \(g\) intertwines, the ordinary laws on \(U^{m+1}\) give
\((\beta+A_2)g=g(\beta+A_1),\qquad A_i\in\frP^{-m}.\)
Indeed the annihilator of the intersection of the two translated matrix lattices is the sum of their annihilators, and \((\frP^t)^\perp=\frP^{1-t}\) for conductor one. We give both arguments for putting this relation in the chain normalizer.

\noindent\(\bullet\)\enspace If \(\delta\ge m\), put \(Z_i=\varpi^a(\beta+A_i)\), so \(Z_i-Z\in\frP^{2+m}\). There is a factorization \(g\in U^m B^\times U^m\). To see this, let \(l\) be the minimum shift of vector valuation by \(g\), and choose \(v_1\) attaining it, with \(w_1=gv_1\). The leading map of degree \(l\) commutes with the leading two-step translation of \(Z\). Hence every vector of the parity of \(v_1\) attains the minimum, since each graded line has dimension one and the translation is invertible. Take \(w_2\) of parity opposite to \(w_1\) and \(v_2=g^{-1}w_2\). Necessarily \(v_2\) has parity opposite to \(v_1\). The bases \((v_i,Zv_i)_{i=1,2}\) and \((w_i,Zw_i)_{i=1,2}\) each have four distinct weights modulo four. Replacing \(Z\) by \(Z_1\) in the first and \(Z_2\) in the second changes each basis by \(U^m\). The map between the unmodified bases is \(E\)-linear, and the map between the modified bases is \(g\), proving the factorization.

Remove the two \(U^m\) factors. For \(g\in B^\times\) the determinant characters on the intersection of the \(U_B^j\)'s cancel. By \eqref{calc:254b} the same dual-lattice argument over \(E\) gives a common conjugacy of \(M_G+C_i\), \(C_i\in\frP_B^{1-j}\). The perturbations have relative grade \(u+1-j=j\). The odd shift \(-u\) is invertible on the graded lines and interchanges the two parities. Therefore the minimum shift of \(g\) is attained on both parities, by the leading commutation as above. Thus \(g\) normalizes the chain. On \(1,G\) it agrees with multiplication by \(g(1)\) to relative grade \(j\). This puts it in \(L^\times U_B^j\), contained in \(J\) by \eqref{calc:255b} and \(\delta\ge m\).

\noindent\(\bullet\)\enspace If \(\delta<m\), set \(\nu=(\delta-1)/2\). At \(b_i=\varpi^a(\beta+A_i)\) the expression \(f(b_i)b_i^{-\nu}/\varpi\) agrees with \(yb^{-\nu}\) to relative grade at least \(m-\delta>0\). Thus the leading map of \(g\) commutes with the invertible one-step translation. As before the minimum is attained everywhere and \(g\) normalizes the chain. Remove a field translation to make it a chain unit. Now \(\Delta=g^{-1}\beta g-\beta\in\frP^{-m}\), and \(g\) commutes with \(Z\) to relative grade \(\delta\). It agrees with a chain unit in \(B\) modulo \(\frP^\delta\) by extending its two columns on \(1,Y\) \(E\)-linearly. This identifies the two \(H\)'s. As in the check for \(d\), the determinant and \(\gamma\)-trace cancel and the denominator error is invisible. Hence \(\Delta\) annihilates \(\frP_B^j\).

Write \(\Delta=\Delta_0+\Delta_1\) with \(\Delta_1\in\frP^{1-j}\) and \(\Delta_0\in B^\perp\cap\frP^{-m}\), by trace duality. We use the whole linear term of the quadratic polynomial. Since \(B^\perp=[Z,\End_F L]\) by cyclicity and dimension,
\(Z\Delta_0+\Delta_0 Z-(\Tr z)\Delta_0=0\)
by the quadratic equation, in either characteristic. In \((f(b+\varpi^a\Delta)-f(b))/\varpi\), the contribution of \(\Delta_0\) thus has grade at least \(m+\delta\), that of \(\Delta_1\) at least \(2m+1-j=\delta+j\), and the square at least \(2m\). All are \(\ge\delta+j\). No bound involving \(2i\) is necessary. The element \(g\) now commutes with \(yb^{-\nu}\) to relative grade \(j\). On the first four powers of this uniformizer it agrees with multiplication by \(g(1)\) to that precision. After dividing by the field unit write \(g=1+X\), \(X\in\frP^j\). Then \([X,Z]\in\frP^{m+2}\) by commutation with \(b\) to relative grade \(m\) and \(j+\delta\ge m+1\). Extending the same two columns gives \(X\in\frP_B^j+\frP^m\), as desired.

\proofstep{3}{The extension and its sign}\hypertarget{proofstep:5424232}{}  
Fix an extension of \eqref{calc:255a} to \(U_D^1\), and
denote the resulting character of \(H^1\) by \(\phi_1\).
Put \(Q=\frP^m/\frP^{m+1}\) and let \(R\) be the image of
\(\frP_B^m\) in \(Q\). Then \(J^1/H^1=Q/R\). Indeed if
\(dh\in U^m\) with \(d\in U_D^1\) and \(h\in H\), then
\(d\in U_D^j\subset H\), and \(H\cap U^m=U_B^m U^{m+1}\).

Consider the representation \(\eta\) induced from \(\phi_1\)
to \(J^1\). Its restriction to \(H^1\) is scalar by Step~1.
For \(x,x'\in Q\) with lifts \(X,X'\), set
\[
 \begin{aligned}
 S(x)&=\psi_F(-\tr_F(\beta X))\eta(1+X),\\
 b_*(x,x')&=\overline{\tr_F(\beta XX')}.
 \end{aligned}
\]
The ordinary character cancels a change of lift, since
\(m+(m+1)>2m\). For the residue character \(\Psi\) of \(\psi_F\),
multiplication gives
\[
 S(x)S(x')=\Psi(b_*(x,x'))S(x+x').
\]
The pairing \(b_*\) is perfect by lattice duality and the
invertible leading shift of \(\beta\). The radical of
\(b_*-b_*^t\) consists of the arrows commuting with the
leading translation by two places. These have two free
entries, precisely the \(E\)-linear grade \(R\).
Also \(b_*(R,R)=0\). Indeed we can replace \(\beta\) by
\(\gamma\) here since \(2m>u\). The product then lies
in the integral \(E\)-chain order, and
\(\Tr_{E/F}\OO_E\subset\pp_F\). Thus both annihilators
of \(R\) under \(b_*\) equal \(R\).

For \(X\in\frP_B^m\), the \(E\)-trace has order at least
\(a\) and the \(E\)-determinant has order at least \(m\).
The character \(\chi_E\) is ordinary on \(U_E^a\) and trivial
on \(U_E^m\), since \(\gamma\pp_E^m\subset\OO_E\).
Hence \eqref{eq:calculation-85} gives \(S(r)=1\) for \(r\in R\).

Separate the arrows according to the parity of their source.
Within each parity all products vanish on the graded space.
The operators of each parity therefore give an action of
one line of \(Q/R\). The two lines pair perfectly under
the commutator. In any irreducible summand of \(\eta\),
the second line permutes all weights of the first simply
transitively. The translates of a fixed vector of the first
line by the second span a stable subspace of dimension \(q\).
Thus each summand has dimension \(q\), and this basis
determines its action uniquely. By reciprocity this is the
unique irreducible representation of \(J^1\) above \(\phi_1\).
We retain the notation \(S\) on this representation.

It is invariant under \(D^\times\) by uniqueness. Since
\(D^\times/U_D^1\) is the product of the central residue
lifts and an infinite cyclic group, a residue character and
an intertwining operator for one uniformizer extend it to \(J\).
All extensions arise in this way by Schur's lemma. Write
\(\Lambda\) for such an extension. Conjugation by \(b\)
preserves both parity spaces and fixes \(R\) pointwise.
Its square acts trivially on the arrows, since the leading
term of \(b^2\) is a ground scalar. In residue characteristic
two, \((\operatorname{Ad}b-1)^2=0\) on \(Q\). Its image
therefore lies in \(R\). On each parity the difference
contributes no multiplier, and the trace correction is
invariant. Thus \(\Lambda(b)\) is scalar. Since \(v_D b=2\),
the entire even-valuation subgroup acts by a character
\(\lambda_{\rm ev}\).

After an unramified twist assume unitarity and take the inner
product linear in the first variable. Let \(v\) be a unit vector
fixed by the operators on arrows from odd to even grades.
For \(d\in D^\times\) of odd valuation, \(\Lambda(d)v\)
is fixed by the opposite line. Averaging over that line gives
\[
 |\langle\Lambda(d)v,v\rangle|^2=q^{-1},
\]
since every nonidentity translate of \(v\) is orthogonal to it.
Dividing \(\Lambda(d)\) by a square root of \(\lambda_{\rm ev}(d^2)\)
gives a self-adjoint involution. Hence
\(\sqrt q\,\langle\Lambda(d)v,v\rangle\) squares to
\(\lambda_{\rm ev}(d^2)\). This extends \(\lambda_{\rm ev}\)
multiplicatively, since two elements of odd valuation differ
by one of even valuation. Taking \(\Lambda(d)v\) in place of
\(v\) gives the same value. The formula commutes with
unramified twists, and twisting by characters of
\(D^\times/U_D^1\) realizes each field extension exactly once.

Finally an intertwiner between any two such extensions must intertwine \(\phi\), hence belongs to \(J\). The \(\phi\)-space in compact induction is supported on \(J\) by the same assertion. Translating a nonzero value to the identity and averaging against \(\phi^{-1}\) proves irreducibility. Conversely any irreducible smooth representation containing \(\phi\) contains one of these \(J\)-representations by compactness modulo centre and the preceding weight calculation. Reciprocity gives exhaustion and distinguishes the extensions.

\proofstep{4}{A multiplicative correction when \(u<m\)}\hypertarget{proofstep:5427555}{} Suppose that \(u<m\). 

Here \(\delta>m\). Allow arbitrary character extensions
of \(\lambda_D\) to \(D^\times\) and of the quadratic
approximant label to \(E^\times\), fixing the latter.
For \(x\in L^\times\) put
\begin{equation*}
\fitmath{.987\linewidth}{Q_x=\widetilde M_xM_x^{-1},\qquad
 c(x)=\psi_F\tr_F\big(\beta(Q_x-1)\big).}
\end{equation*}
There is an actual bijection of field characters
\begin{equation}\label{calc:255c}
\fitmath{.86\linewidth}{{\qquad
  \xi_0(x)=
      \frac{\lambda_D(\ell x)}
      {\chi_E(N_{L/E}x)c(x)},\qquad
  \xi_0(1+y)=\psi_E^\circ(\Tr_{L/E}(Gy))
                \quad(v_Ly\ge j) .
 \qquad}}
\end{equation}
The right hand labels are exactly the ordinary field
labels for the odd rank-two coefficient \(G\). At this
stage the extension to a uniformizer is an independent
character value. It has not been identified with the
phase of a quartic Heisenberg operator.

Indeed \(Q_x\in1+\frP^\delta\) by \eqref{calc:255b}.
For \(x,x'\in L^\times\) let
\(d=(\ell x)(\ell x')/\ell(xx')\in U_D^\delta\).
The exact identity, with \(M_d^D\) denoting field
multiplication on the quartic, is
\(Q_x\, M_x Q_{x'}M_x^{-1}= M_d^D Q_{xx'}.\)
We apply the linear trace of \(\beta\) after subtracting
one. Products of changes vanish because \(2\delta>2m\).
In the conjugated term the coefficient can be restored
to \(\beta\) because \(M_x\) commutes with \(\gamma\)
and \(\beta-\gamma\) has order \(-2m+\delta\).
Thus
\(c(x)c(x')/c(xx')=\lambda_D(d)\)
by the ordinary law on \(U_D^{m+1}\). This proves
multiplicativity of \eqref{calc:255c}. At \(1+y\) the correction
reduces to the last factor of \eqref{calc:255a} by \(2j+\delta>2m\),
giving the claimed ordinary law.

Conversely prescribe \(\lambda_D(\ell x)\) by the
product on the right of the rearranged formula. The
map \(\ell\) is a bijection on nonzero elements.
The prescription has \eqref{calc:255a}, hence the ordinary law
on \(U_D^{m+1}\). To verify its multiplicativity without
assuming it, divide the prescribed function by any
one solution obtained from an extending \(\lambda_D\).
The quotient is a character of \(L^\times\) trivial
on \(U_L^j\), transported by \(\ell^{-1}\). It remains
a character because \(\delta\ge j\) and the multiplicative
discrepancy has order at least \(\delta\). This proves
surjectivity and injectivity.

For \(u=m\) the same proof gives a bijection on
principal units. Indeed \(Q_x-1\) has order at
least \(\delta+1\) for a principal unit by \eqref{calc:255b}
applied to \(x-1\), and the conjugation error then
also has strict positive margin. For \(u>m\), \eqref{calc:255a}
still holds. The previous argument on all units
would encounter products of order \(2\delta\le2m\).

\proofstep{5}{The remaining grades when \(u\ge m\)}\hypertarget{proofstep:5430320}{} Suppose instead that \(u\ge m\). 

The following sharper form locates the exact range
supplied by the linear correction. Put
\begin{equation*}
\fitmath{.987\linewidth}{t=u-m+1=m-\delta+1,\qquad
           1\le t\le j,\qquad j-t=(\delta-1)/2 .}
\end{equation*}
Formula \eqref{calc:255c} gives a bijection on
\begin{equation}\label{calc:255d}
\fitmath{.86\linewidth}{U_D^t\longleftrightarrow U_L^t}
\end{equation}
between the indicated character restrictions. Indeed
for \(x\in U_L^t\) the order of \(Q_x-1\) is at least
\(\delta+t=m+1\). The conjugation error in the
coefficient is of order at least \(-u+t\), by taking
the commutator with \(M_x-1\). Its product with the
other correction has order at least
\(-u+t+\delta+t=2\). The discrepancy \(d\) in the
proof of \eqref{calc:255c} is in \(U_D^{m+1}\). The same proof
therefore applies, including its inverse on these
subgroups. It also applies after adjoining the common
Teichm\"uller units and \(\varpi^\mathbf Z\), on which
the two multiplication operators agree exactly.

Consequently for these marked data the still unassigned
principal-unit values on each side form a torsor of size
\(q^{u-m}\), the order of \(U^1/U^t\). This counts
extensions of the fixed restriction. It says nothing
about the number of inequivalent quartic supercuspidals.
In particular no choice of matching between the two
torsors follows just from that count.
\end{proof}

\begin{lemma}[The first missing unit grade above the midpoint]\label{calcs:E2.2}
For the marked mixed-characteristic data of
\eqref{calc:254a}--\eqref{calc:255d}, put
\(r=u-m>0\), which is even. The field-character
comparison on \(U^{r+1}\) extends explicitly to
\(U^r\). If \(4\mid r\), the quotient
\(f_\lambda\) in the proof is already multiplicative.
If \(r=4k+2\), its correction is
\(\psi_F(t_0[X]^2/2)\), with the ground Teichm\"uller
lift and \(t_0=\varpi^{2k+2-a}A_1\), as specified
in the proof. This gives a bijection on the extensions
of each corresponding pair of restrictions. After this
grade, the unassigned principal extensions number
\(q^{r-1}\) on each side before central conditions.
Identification with the signed Heisenberg and pair factors
is still required.
\end{lemma}
\begin{proof}
Work in mixed dyadic characteristic with the marked coefficient fields and the maps of \eqref{calc:254a}--\eqref{calc:255d}. Write \(r=u-m>0,\ \delta=m-r,\ a=(m+1)/2\). In this construction \(r\) is even, \(\delta\) is positive odd, and Proposition~\ref{calcs:E2.1} gives the comparison on \(U^{r+1}\). It extends explicitly to \(U^r\) as follows. Write \(\Delta=\widetilde M_z-M_z,\ \beta-\gamma=\varpi^{-a}\Delta\), and write \(A(z)=A_0+A_1z,\ B(z)=B_0+B_1z\) as in \eqref{calc:254a}. For \(x\in U_L^r\) let
\begin{equation*}
\fitmath{.987\linewidth}{f_\lambda(x)=\lambda_D(\ell x)/\big(\chi_E(N_{L/E}x)c(x)\big),
 \qquad c(x)=\psi_F\tr_F\big(\beta(Q_x-1)\big).}
\end{equation*}
Here \(\psi_F\) has conductor the first prime. If \(4\mid r\), \(f_\lambda\) is already multiplicative on \(U_L^r\). If \(r=4k+2\), define \(X\in k_F\) by \(x-1\equiv\varpi^k[X]z\bmod\pp_L^{r+1}\), and put \(t_0=\varpi^{2k+2-a} A_1\in\OO_F^\times\). A character on \(U_L^r\) extending the assigned restriction in Proposition~\ref{calcs:E2.1} is
\begin{equation}\label{eq:calculation-86}
\fitmath{.86\linewidth}{f_\lambda(x)\,\psi_F(t_0[X]^2/2).}
\end{equation}
The formula uses the ground Teichm\"uller lift of the residue. It gives a bijection on the extensions of each corresponding pair of restrictions on \(U^{r+1}\).

To calculate its defect, write \(D_x=Q_x-1\in\frP^m\) by \eqref{calc:255b}, and \(d=(\ell x)(\ell y)/\ell(xy)\). Then \(d-1\) has order at least \(\delta+2r=m+r\): the difference of the two products of increments is \((\widetilde M_{x-1}-M_{x-1})(y-1)\) in the common filtered space. Thus \(\lambda_D(d)\) is given by the ordinary trace. Expanding the exact identity in \eqref{calc:255c},
\begin{equation*}
\fitmath{.987\linewidth}{f_\lambda(x)f_\lambda(y)/f_\lambda(xy)
 =\psi_F\tr_F\!\left(\beta D_xD_y+
                  [\beta-\gamma,M_{x-1}]D_y\right).}
\end{equation*}
Indeed \(D_x M_xD_y M_x^{-1}\) differs from \(D_xD_y\) in order at least \(2m+r\). The discarded product involving \(d-1\) has the same bound. The conjugated trace has coefficient \(M_x^{-1}[\beta-\gamma,M_{x-1}]\), where the commutator has order at least \(-u+r=-m\). Replacing \(M_x^{-1}\) by one in its product with \(D_y\) is therefore valid. All positive radical orders have matrix trace in \(\pp_F\).

For \(4\mid r\) the leading increments are scalar ground elements. They give \(D_x,D_y\in\frP^{m+1}\) and no contribution. For \(r=4k+2\) one has \(D_x\equiv\varpi^k[X]\Delta\bmod\frP^{m+1}\). The commutator trace vanishes at the required precision by \(\tr([\Delta,M_z]\Delta)=0\). For the remaining trace the exact identity is
\begin{equation*}
\fitmath{.987\linewidth}{\tr_F(\beta\Delta^2)=
 \varpi^{2-a}\big(A_1+B_0B_1+(\Tr_{E/F}z) B_1^2
                                      +\varpi B_1^3\big).}
\end{equation*}
In the four-vector basis of \eqref{calc:254b} the nonzero columns of \(\Delta\) are its second and fourth, \(\varpi Y,\ \varpi(A_0+A_1z+B_0Y+B_1zY)\). Hence \(\Delta^2\) has only a fourth column and multiplying by \(\beta=\varpi^{-a}(M_z+\Delta)\) gives the stated fourth diagonal entry. The valuation basis gives \(v_FA_1=(\delta-1)/2\), \(v_FB_0\ge\lceil(\delta+1)/4\rceil,\ v_FB_1\ge\lceil(\delta-1)/4\rceil\). Using \(v_F(\Tr z)\ge1\), each of the three \(B\)-terms is strictly deeper than \(A_1\), for either odd residue class of \(\delta\bmod4\).

The resulting defect is exactly \(\psi_F(t_0[X][Y])\). It is a nondegenerate symmetric pairing on the residue grade. It has nontrivial diagonal since Frobenius is bijective, so the unmodified \eqref{calc:255c} fails here. The Teichm\"uller identity \([X+Y]-[X]-[Y]\in2\OO_F\) implies \(([X+Y]^2-[X]^2-[Y]^2)/2\equiv[X][Y]\bmod 2\OO_F\). This proves \eqref{eq:calculation-86}; a sign-valued correction alone cannot have this diagonal. Finally a character extends from \(U_D^{r+1}\) to \(U_D^r\), and the quotients of any two extensions are exactly the residue characters of that single grade. The map \(\ell\) induces the identity on its residue coordinate under the chosen bases. Thus \eqref{eq:calculation-86} identifies these torsors in both directions. It gives a field-character prescription; identifying it with the signed Heisenberg and pair factors in the higher families is still necessary.

Ground units can also be adjoined to either construction: \(\ell(ax)=a\ell(x)\), \(Q_{ax}=Q_x\) for \(a\in F^\times\), and ground scalars act by the given central characters when those have been fixed compatibly. Before central-character conditions, the still-unassigned principal extensions after Lemma~\ref{calcs:E2.2} number \(q^{r-1}\) on each side. In particular \(u=m+2\) leaves only the first principal-unit grade after this calculation.
\end{proof}

\subsection{Weight spaces and the sign of the field character}

\begin{lemma}[Actual weight lines at and above the midpoint]\label{calcs:E2.3}\label{calc:255f}
Let \(\Lambda\) be the actual extended compact type
of \eqref{calc:257a}. For \(r=u-m>0\) with
\(r\equiv2\pmod4\), the corrected field character
constructed in Lemma~\ref{calcs:E2.2}, multiplied by
\(\chi_E\circ N_{L/E}\), occurs on an actual
one-dimensional weight space for \(M(U_L^r)\).
All \(q\) character weights occur once. If \(4\mid r\),
that grade acts scalarly. For every element of order
\(r-1\), the next embedded principal unit lies outside
\(J^1\), so further comparison requires another calculation.
At \(u=m\), the entire torus lies in \(J\); its
principal units act scalarly, while the even-valuation
subgroup has exactly two weights, each of multiplicity
\(q/2\).
\end{lemma}
\begin{proof}
We use the actual extended compact type \(\Lambda\) of \eqref{calc:257a}, with its Heisenberg operators \(S(d)=\psi_F(-\tr_F(\beta D))\Lambda(1+D)\) on the plane \((\frP^m/\frP^{m+1})/R\). At \(r=u-m>0\), the copy \(M(U_L^r)\) lies in \(J^1\), since \(\widetilde M_x\in U_D^1\) and \(Q_x\in1+\frP^m\). For \(r=4k+2\), the character in \eqref{eq:calculation-86}, multiplied by \(\chi_E\circ N_{L/E}\), occurs on an actual one-dimensional simultaneous eigenspace of \(\Lambda\) on \(M(U_L^r)\). Indeed
\begin{equation*}
\fitmath{.987\linewidth}{\Lambda(M_x)=\lambda_D(\ell x)c(x)^{-1}S(\overline{Q_x-1})^{-1}.}
\end{equation*}
The leading displacements are the multiples of \(d=\overline{\varpi^k\Delta}\). Its image modulo \(R\) is nonzero since \(b_*(d,d)\ne0\) by Lemma~\ref{calcs:E2.2}, whereas \(b_*(R,R)=0\). On this additive line the multiplier is the symmetric residue form in Lemma~\ref{calcs:E2.2}. After splitting it by the displayed refinement there, the commuting operators have all \(q\) character weights exactly once. Indeed a vector in any weight is carried through all \(q\) weights by conjugation with operators on a transverse line, using perfection of the alternating commutator form. The representation has dimension \(q\). In particular the specified refinement is realized, as is each character translate. For \(4\mid r\) the entire grade has zero displacement and acts scalarly.

There is a precise limit to using this same embedded torus on the next grade. For any \(y\in L\) of order \(r-1\), one has \(M_{1+y}\notin J^1\). Since \(\widetilde M_{1+y}\in U_D^1\), it suffices to test \(Q_{1+y}\). The identity
\([M_z,\widetilde M_y-M_y]=-[\Delta,\widetilde M_y]\)
uses commutativity of both field algebras. On the associated graded space the leading operator of \(\Delta=\varpi M_Y\diag(e_{12},e_{12})\), of grade \(\delta+2\), kills exactly the two homogeneous lines of weights \(0,\delta\bmod4\) and is nonzero on the other two. Since the leading term of multiplication by \(\ell y\) translates all four homogeneous lines by odd degree \(r-1\), it cannot preserve that kernel. The right commutator therefore has exact grade \(\delta+2+r-1=m+1\). By \eqref{calc:255b}, \(\widetilde M_y-M_y\) has order at least \(m-1\); the commutator shows its grade-\((m-1)\) part fails to commute with the leading \(M_z\). This is also the leading part of \(Q_{1+y}-1\). Every element of \(J^1\) first differing from one at grade \(m-1\) has an \(E\)-linear leading part. To see this use \(J^1=U_D^1(1+\frP_B^j)(1+\frP^m)\). A field increment below both \(j,m-1\) cannot be cancelled by the last two factors. At field increments of order at least \(j\), \eqref{calc:255b} allows ordinary \(L\)-multiplication modulo grade \(m\), since \(j+\delta\ge m+1\). If \(j=m\), the grade \(m-1\) can only come from the field increment itself, again \(E\)-linear by \eqref{calc:255b}. This proves the asserted failure of membership. A different calculation is required at these tests or to continue the field prescription.

At the boundary \(u=m\), one instead has \(\delta=m\) and \(M(L^\times)\subset J=D^\times J^1\) on the whole torus: \(Q_x\in1+\frP^m\) for any nonzero \(x\) by \eqref{calc:255b}. On \(U_L^1\) the displacement is in grade \(m+1\), so this torus acts by the scalar \(\lambda_D(\ell x)c(x)^{-1}\), recovering the principal prescription of \eqref{calc:255c}. The elements of \(L^\times\) of even valuation have exactly two weights, each of multiplicity \(q/2\). They are generated modulo residue units and principal units by \(z\) (valuation two), with \(z^2\) a scalar uniformizer times an integral unit. The integral units act scalarly since the Teichm\"uller units are ground scalars. At \(z\), \(\Lambda(M_z)\) is a scalar multiple of \(S(\overline{\Delta M_z^{-1}})^{-1}\), using that \(\widetilde M_z\) has even valuation and acts scalarly by \eqref{calc:257a}. The kernel of this grade-\(m\) displacement on the four homogeneous lines is a translate of \(\{0,\delta\}\); it is not invariant under translation by two. Thus the displacement is outside \(R\), the graded \(E\)-linear subspace. Its operator has trace zero by conjugation against a residue operator with nontrivial commutator character. Its square is scalar, so the two opposite eigenvalues both occur with the asserted multiplicities. This gives the actual even-valuation weight ambiguity at \(u=m\). The signed comparison in Proposition~\ref{calcs:E2.4}--\ref{calcs:E2.7} distinguishes the extensions.
\end{proof}

\begin{proposition}[The even field sign and the standard factors]\label{calcs:E2.4}
For the marked presentation of
\eqref{calc:254a}--\eqref{calc:255a}, the field
label is recovered from the extended type by
\begin{equation}\label{calc:257a}
 \lambda_D(d)=\sqrt q\,\langle\Lambda(d)v,v\rangle
 \qquad(v_Dd\text{ odd}),
\end{equation}
where \(v\) is the unit vector on the specified graded
parity weight line. This defines a multiplicative extension
of the even action, independent of the maximizing quadratic.
All signed standard twists are given by
\eqref{calc:257b}, with Swan \(2m\) below \(2h=m\)
and \(4h\) above it. The full family of standard twists
leaves this odd-valuation sign undetected; the unramified
quadratic twist reverses it.
\end{proposition}
\begin{proof}
Normalize to
unitary representations when taking phases and restore
unramified twists afterwards.

\proofstep{1}{The valuation sign and the ordinary average}\hypertarget{proofstep:5446179}{}

Use \(Q,R,b_*,S\) and the parity line of Step~3 of
Proposition~\ref{calcs:E2.1}. The calculation there gives
\eqref{calc:257a}. The parity spaces are intrinsic to the
chain with \(\OO_D\) at zero, and the correction in \(S\)
uses only \(\beta\). Thus changing the maximizing quadratic
does not alter this normalization. The unramified quadratic
twist reverses the odd value and fixes \(\lambda_{\rm ev}\).

For the ordinary matrix test we need the full average,
including its sign. On \(x+R\) one has
\(S(x+r)^{-1}=\Psi(b_*(x,r))S(x)^{-1}\). Since the
annihilator of \(R\) under \(b_*\) is \(R\) itself,
\[
 \sum_{x\in Q}S(x)^{-1}=|R|\,\mathrm{id}.
\]
In the Godement--Jacquet integral the inverse ordinary
character on \(1+\frP^{m+1}\) has Fourier support
\(\beta(1+\frP^m)\). Thus the variable matrix factor in
the dual integral is this positive scalar average followed by
\(\Lambda(\beta)^{-1}=\lambda_{\rm ev}(\beta)^{-1}\mathrm{id}\).
The original integral is a positive multiple of the pairing.

\proofstep{2}{Scalar factors in characteristic zero}\hypertarget{proofstep:5448173}{} 

Let \(\mu\) have height \(h\) and ordinary coefficient
\(C\) for \(\psi_F\), taking \(C=0\) at height zero.
Put \(D_C=\beta+C\) and \(N=N_{D/F}\).
The compact root in conductor-one normalization is
\begin{equation}\label{calc:257b}
\fitmath{.86\linewidth}{{\begin{aligned}
 w(\Pi\mu,\psi_F)
    &=\psi_F(\Tr_{D/F}\beta+4C)
          \lambda_{\rm ev}(D_C)^{-1}\mu(ND_C)^{-1}
                                  &&(2h<m),\\
    &=\psi_F(\Tr_{D/F}\beta)
          \lambda_{\rm ev}(D_C)^{-1}
          \mu(ND_C/C^4)^{-1}w(\mu,\psi_F)^4
                                  &&(2h>m).
 \end{aligned}}}
\end{equation}
The Swan exponents are \(2m,4h\) respectively. For the
first identity the determinant on \(1+\frP^m\)
has trace increment of order at least
\(\lceil m/4\rceil>h/2\) and every higher minor has
order at least \(\lceil m/2\rceil>h\). The twist
is the linear trace with \(C\). Thus the same average
applies at \(D_C\), since the scalar has strictly
higher order than \(\beta\). The fixed Fourier
phase uses the full trace of \(D_C\), including
\(4C\), which need not be invisible when \(h\ge2e\).

For the upper range use the inverse ordinary test at
\(D_C\) on \(1+\frP^{2h+1}\) and compare with
the test at \(C\) for \(\mu\circ\det\). Both have
the required linear law there by the trace and minor
bounds, and both dual integrals use \(1+\frP^{2h}\)
after division by the coefficient. Since \(2h\ge m+1\),
the quartic action on this group is the ordinary
law for \(\beta\). It cancels the difference of the
variable additive phases. The entire determinant twist
on this group is common, including its middle value.
The coefficient ratio is principal, so the volumes and
absolute values agree. The reference has the fourth
power of the rank-one factor by the unramified shifts
of sum zero in its inducing data. This proves \eqref{calc:257b}.
Both \(D_C\)'s have even valuation. Thus even the full
family of standard twists leaves the sign in \eqref{calc:257a}
undetected.
\end{proof}

\subsection{Standard twists and compact pair factors}

\begin{proposition}[Standard twists through the quadratic approximant]\label{calcs:E2.5}
Assume \(u<m\). Let \(\tau_0\) be the quadratic
approximant with coefficient \(\gamma\) and label
\(\chi_E\), and let \(\rho\) be the genuine odd
rank-two representation over \(E\) of Swan \(u\) defined by
\((G,\xi_0)\) in \eqref{calc:254a}--\eqref{calc:255a},
using \(\psi_E^\circ\) and the field sign of
\eqref{calc:257a}. For every scalar character \(\mu\)
with ordinary coefficient \(C\) as in
\eqref{calc:257b},
\begin{equation}\label{calc:258a}
\fitmath{.86\linewidth}{{\begin{aligned}
    \omega_\Pi&=\omega_{\tau_0}^2\,\omega_\rho|_{F^\times},\\
    w(\Pi\mu,\psi_F)
       &=w(\tau_0\mu,\psi_F)^2\,\omega_\rho(\gamma+C)^{-1}.
 \end{aligned}}}
\end{equation}
The corresponding identity holds for epsilon factors.
\end{proposition}
\begin{proof}
Write \(\gamma=\varpi^{-a}z\). The epsilon identity
follows from the phase identity since the quartic Swan
is twice the twisted quadratic Swan. We use the full field
label on \(E^\times\) and the ground trace in \eqref{calc:257b}.

The central assertion follows at once from \eqref{calc:255c} on
\(F^\times\), since \(Q_x=1\) there. For the phase,
use the ordinary rank-two Godement--Jacquet calculation.
With \(x=\gamma+C\), the two formulas for \(\tau_0\)
are \eqref{calc:257b} with \(\beta,D_C,\lambda_{\rm ev},N\)
replaced by \(\gamma,x,\chi_E,N_{E/F}\) and each
degree four in the scalar terms replaced by two.
Indeed for \(2h<m\) the ordinary test and its dual use
the same group of grade \(a=(m+1)/2\) and the twist
is linear there. For \(2h>m\) use the scalar reference
on grades \(h+1,h\), both in the ordinary range.
In particular the lower phase contains \(2C\).

In \eqref{calc:255c}, \(\ell x=\beta+C\) and
\begin{equation*}
\fitmath{.987\linewidth}{\begin{gathered}
     Q_x=1+U,\qquad U=(\beta-\gamma)(\gamma+C)^{-1},\\
     \nu_{\mathfrak A}U\ge d=\max(2m,4h)-u,\qquad
     N_{D/F}(\beta+C)=N_{E/F}(x)^2\det_F(1+U).
 \end{gathered}}
\end{equation*}
Here \(\gamma\) in the matrix expressions is repeated.
One has \(d>2h,\ d>u\), since \(u<m\).
Hence the trace of \(U\) has order \(>h/2\) and
its higher minors have order \(>h\). The determinant
factor contributes exactly
\(\mu(\det_F(1+U))=\psi_F(C\tr_F U)\).
Moreover
\begin{equation*}
\fitmath{.987\linewidth}{\tr_F(\beta U)+ C\tr_F U
       =\tr_F(\beta-\gamma)
           +\tr_F((\beta-\gamma)U)
       \equiv\tr_F(\beta-\gamma)
                                                  \pmod{\pp_F}.}
\end{equation*}
Thus the correction \(c(x)\) and the determinant
factor cancel the whole difference of the fixed
additive phases. Finally
\(\chi_E(N_{L/E}x)=\chi_E(x)^2\) and
\(\xi_0(x)=\omega_\rho(x)\). This proves \eqref{calc:258a}
for both ranges and for arbitrary scalar labels.
\end{proof}

\begin{proposition}[The signed compact factor at the marked test]\label{calcs:E2.6}
For every marked datum of
\eqref{calc:254a}--\eqref{calc:257a}, including
\(u\ge m\),
\begin{equation}\label{calc:262a}
\fitmath{.86\linewidth}{{w(\Pi\times\tau_0^\vee,\psi_F)
    =\lambda_D(g_\gamma(\beta))^{-1}
         \chi_E(f_\beta(\gamma))\,\psi_F(2\varpi^{1-a}B_1).
        }}
\end{equation}
When \(u<m\), this equals
\(\omega_\rho(\gamma)^{-1}w_E(\rho,\psi_E^\circ)\).
Together with the conductor calculation, it proves the
full gamma identity at the marked test in the range of
\eqref{calc:260b}, including every unramified twist of
that test.
\end{proposition}
\begin{proof}
Formula \eqref{calc:262a} implies \eqref{calc:261b}.
Consequently in \eqref{calc:260a} with \(u<m-2i\) the marked
comparison includes the full individual signed factor
at \(T\). We give the integral because in mixed
characteristic the two equal simple-root contributions
in the upper triangular matrix must both be retained.

\proofstep{1}{Whittaker vectors and the direct integral}\hypertarget{proofstep:5455002}{} 

Write \(\delta=2k+1,\ d=\lceil j/2\rceil\) and
\(\psi_a(x)=\psi_F(\varpi^{-a}x)\). On the quartic use
the basis \(1,b,y,by\) and the generic character
\(n\longmapsto\psi_a(n_{12}+\varpi n_{23}+n_{34}).\)
We use \(\psi_a^{-1}\) on the quadratic unipotent, with
basis \(1,z\), and the dual of the test type.
The order of a block in the quartic chain is twice
its order on the period-two chain, plus target offset
minus source offset, with offsets \(0,\delta\).
Denote the period-two radical by \(\frP_2\).
In particular both diagonal blocks have even degrees.
Write
\begin{equation*}
\fitmath{.987\linewidth}{H'=(1+\frP_B^j)(1+\frP^m),\quad
  J=D^\times H',\quad
  \mathcal H=M_{U_E^d}(1+\frP_2^a).}
\end{equation*}
Here \(J\) is the extended type group. We use the vector
\(v\) of \eqref{calc:257a} for both entries of the quartic type
coefficient, with the second entry fixed as functional.
Its upper off-diagonal grade-\(m\) law is exactly the
ordinary trace with \(\beta\). The global right laws
on the lower and upper block radicals are therefore
the ordinary trace on
\begin{equation*}
\fitmath{.987\linewidth}{n_-(L'),\quad L'\in\frP_2^{a-k},
           \qquad
    n_+(L'),\quad L'\in\frP_2^{a+k}.}
\end{equation*}
The two physical grades are at least \(m+2,m\)
respectively, including when \(a-k\le0\).

For precision on support, in a decomposition
\(nM_\alpha^D h'\) with \(n\) upper unipotent, \(\alpha\)
an arbitrary field multiplier
and \(h'\in H'\), a fixed last row forces the multiplier
into \(U_D^j\). Indeed the last coordinate functional
kills \(\pp_D^{\delta+3}\) modulo
\(\pp_F\) and is nonzero on the preceding
grade. Composing it with \(h'^{-1}-1\) raises its
argument by at least \(j\). Comparison with multiplication
by the difference of the field multiplier from one
gives the assertion, since multiplication maps ideals
onto ideals. A fixed first vector gives the same
assertion directly by acting on \(1\), which \(n\)
fixes. By \eqref{calc:255b} these field units are absorbed in
\(H'\), as \(j+\delta\ge m+1\).

For an upper unipotent in \(H'\) take its \(E\)-linear
approximation modulo \(\frP^m\). Its lower block
is zero modulo this ideal and its diagonal multipliers
are one modulo \(\frP_2^a\), by the first
column of each upper unipotent diagonal block.
Keeping just the upper \(E\)-linear off-diagonal
block therefore leaves a correction in
\(1+\frP^m\) with the upper weight. The
\(E\)-linear upper unipotent has determinant one
over \(E\) and zero \(\gamma\)-trace, so its recursive
law is the ordinary trace of \(\beta\) as well.
The upper unipotent character thus obtained is the
one displayed above by the four columns of multiplication
by \(b=\varpi^a\beta\). To justify the Whittaker function, write \(\Psi\) for
this generic character. Both upper factors just used belong
to \(N_4\), so their ordinary traces give \(\Psi\) on
the product by the subdiagonal entries of \(\beta\).
After unitary normalization the functional
\(\ell_v(w)=\langle w,v\rangle\) therefore transforms by
\(\Psi\) on \(N_4\cap J\). For a vector \(f\) of the
compact induction, sum
\(\Psi(n)^{-1}\ell_v(f(ng))\) over
\((N_4\cap J)\backslash N_4\). Each left \(J\)-coset
in the support of \(f\) gives at most one summand.
For \(f\) supported on \(J\) with \(f(1)=w\) this gives
the claimed function on \(N_4J\), zero elsewhere, with
value \(\ell_v(\Lambda(g)w)\) on \(J\). In particular the
same functional works after replacing the right vector
by any translate under \(J\).
We use the analogous quadratic type function, normalized
to be one at the identity.

If a supported argument with either fixed datum has
zero lower-left block, its \(H'\) factor also does.
The two diagonal blocks of that factor lie in
\(\mathcal H\), by the \(E\)-linear approximation
and even diagonal degrees. Hence at
\(\diag(g,I_2)\) the support requires
\(g\in N_2\mathcal H\). Conversely each representative
\(h=M_e k_2\in\mathcal H\) occurs. The upper-left
block of \(\beta\) is multiplication by \(\gamma\),
so the actions are \(\chi_E(e)\) and the ordinary
\(\gamma\)-trace at \(k_2\). They cancel the quadratic
values exactly. The direct integral is a positive
quotient volume.

\proofstep{2}{The dual column}\hypertarget{proofstep:5458660}{} 

In the dual chart used in the proof of Proposition~\ref{calcs:C1.2} for the local functional equation \cite[Theorem~2.7(iii)]{JPSS}, put \(P(g)= \left(\begin{smallmatrix}0&I\\g&0\end{smallmatrix}\right)\)
and use the column block \(C'=c e_2^t\).
Take \(L'\) in the preceding lower radical with second
row zero. Its right character is trivial since the
upper-right block of \(\beta\) is
\(\varpi^{1-a}M_{A(z)}e_{12}\).
Since \(C'L'=0\), we have
\begin{equation*}
\fitmath{.987\linewidth}{P(g)n_+(C')n_-(L')=
   \diag(I-L'C',I)
                   n_+(L'g^{-1})P(g)n_+(C').}
\end{equation*}
The second row of \(L'g^{-1}\) vanishes, hence this
upper block has trivial generic character. Varying the
first row of \(L'\) thus forces the column to be
orthogonal to that entire row lattice for \(\psi_a\).

The row depths are \(\lceil(a-k)/2\rceil\) and
\(\lfloor(a-k)/2\rfloor+1\). Thus the column depths
are \(\lfloor(a+k)/2\rfloor+1,\lceil(a+k)/2\rceil\).
There \(C'\in\frP_2^{a+k}\) and the right
upper character is one, since the lower-left block
of \(\beta\) is \(\varpi^{1-a}e_{12}\). Integration
therefore gives a positive volume times the zero-column
value.

\proofstep{3}{The two simple roots and the overlap}\hypertarget{proofstep:5459849}{} 

Write \(A=A(z),B=B(z)\) as field elements in the next
matrix calculation. Put
\begin{equation*}
\fitmath{.987\linewidth}{V=I+\varpi B_1 e_{12},\qquad
    D'=M_B V+\varpi A_1 e_{12},\qquad
    U=\begin{pmatrix}I&D'\\0&V\end{pmatrix}.}
\end{equation*}
The multiplication table of \eqref{calc:254a} gives
\(P(g)M_y^D=\diag(I,gM_A)U .\)
In particular \(U\) is upper unipotent. Its two relevant
entries are \(D'_{21}=B_1\) and \(V_{12}=\varpi B_1\).
They give the same additive phase, so the full
generic value is
\begin{equation*}
\fitmath{.86\linewidth}{\psi_F(2\varpi^{1-a}B_1).}
\end{equation*}
Also the lower diagonal block of \(U\beta U^{-1}\)
is exactly \(M_\gamma\), since \(M_y^D\) commutes with
\(\beta\) and \(M_A\) with \(M_\gamma\).

We verify the support and all remaining phases.
Write \(\widetilde U=n_+(M_B)\). Both \(U,\widetilde U\)
are in \(1+\frP\), and \(U-\widetilde U\)
has physical order at least \(\delta\).
Indeed \(V-I\) has quadratic chain order at least
\(k+1\) by \(v_E B\ge k+1\). The difference
\(D'-M_B\) has quadratic chain order at least
\(\delta\) by \(v_F A_1=k\) and the bound on \(V-I\).
These are precisely the stated physical bounds.
Since \(k+1+d\ge a\), \(V\) normalizes \(\mathcal H\)
by taking commutators with its field units. It also
normalizes \(N_2\).

At zero column put \(h=gM_A\). Inserting \(M_y^D\)
on the right replaces the vector by
\(\Lambda(y)^{-1}v\). Removing \(U\) on the left
leaves \(q_h=U^{-1}\diag(I,h)U\).
It fixes the first vector and has zero lower-left
block. By the support argument \(V^{-1}hV\in N_2\mathcal H\), hence \(h\in N_2\mathcal H\).
Conversely take \(h=M_e k_2\) as in the direct integral.
With \(\widetilde q_e\) formed using \(\widetilde U\)
in place of \(U\), one has
\begin{equation*}
\fitmath{.987\linewidth}{\widetilde q_e\in1+\frP_B^j,\qquad
    q_{M_e}-\widetilde q_e\in\frP^{j+\delta}.}
\end{equation*}
The recursive value at \(q_{M_e}\) is therefore
\begin{equation*}
\fitmath{.987\linewidth}{\chi_E(e)\,\psi_F\tr_F
   \big(\beta(q_{M_e}-I)-\gamma(\widetilde q_e-I)\big)
      =\chi_E(e).}
\end{equation*}
Indeed \(2j+\delta=2m+1\) kills the product error
as in \eqref{calc:255a}. The first trace is the quadratic trace
of \(\gamma(e-1)\) by the exact lower block just proved,
and the second is the same by \(E\)-linearity.
Likewise \(q_{k_2}\in1+\frP^{m+1}\) has
the ordinary trace of \(\gamma(k_2-I)\).
These operators are scalar on the entire Heisenberg
space. The quadratic vector at \(g=hM_A^{-1}\)
cancels both values and contributes \(\chi_E(A)\).
The remaining overlap has phase \(\lambda_D(y)^{-1}\)
by \eqref{calc:257a}. This proves nonvanishing and accounts for
all variable terms.

\proofstep{4}{Restoring the normalizations}\hypertarget{proofstep:5462659}{} 

First take equal simple-root characters for \(\psi_a\)
by replacing the weighted quartic function \(W(g)\)
by \(W(SgS^{-1})\), \(S=\diag(I_2,\varpi I_2)\).
The direct argument commutes with \(S\), while the dual
becomes \(\varpi^{-1}P(\varpi^2g)n_+(\varpi^{-1}C')\).
Thus the extra central phase is
\(\omega_\Pi(\varpi)^{-1}\chi_E(\varpi)^2\).
Changing \(\psi_a\) back to \(\psi_F\) gives
\(\omega_\Pi(\varpi)^{2a}\chi_E(\varpi)^{-4a}\).
The JPSS sign \(\omega_{\tau_0^\vee}(-1)^3\)
replaces \(A\) by \(-A\) in the field evaluation.
All measures and central-point absolute values have
positive real sign. The total phase is therefore
\begin{equation*}
\fitmath{.987\linewidth}{\lambda_D(\varpi^{-m}y)^{-1}
     \chi_E(-\varpi^{-2m}A)\,\psi_F(2\varpi^{1-a}B_1),}
\end{equation*}
as asserted in \eqref{calc:262a}. One can read the conductor and the full positive normalization directly from this integral, independently of \eqref{calc:248a}. The self-dual column volume at \(\psi_a\) is \(q^{a+1-(a+k+1)}=q^{-k}\); the overlap has modulus \(q^{-1/2}\). The quotient measure on \(N_2\backslash G_2\) is right invariant, so replacing \(h\) by \(hM_A^{-1}\) costs no volume. The direct determinant is a unit, the dual one has valuation \(-\delta\), and the dual exponent in \eqref{eq:normala}'s original JPSS chart is \(s\). This gives \(q^{\delta(s-1/2)}\) before the two changes of normalization. Passing to equal simple roots multiplies the positive part by \(q^{4s-2}\) from \(g\mapsto\varpi^2g,\ C'\mapsto\varpi^{-1}C'\); restoring \(\psi_F\) multiplies it by \(q^{-8a(s-1/2)}\). Since \(\delta+4-8a=-(2m+u)\), the result is exactly \(q^{(2m+u)(1/2-s)}\). Both Euler factors are one. In the
range of \eqref{calc:260b} this proves the full gamma identity at
the marked test, including every unramified twist of it.
\end{proof}

\begin{proposition}[Pair factors throughout the ordinary quadratic label range]\label{calcs:E2.7}
Keep \eqref{calc:254a}--\eqref{calc:258a} with
\(u<m\), and fix the approximating coefficient
\(\gamma\). Put \(m=2a-1\), \(u=2j-1\), and
let \(\tau_\alpha\) have label \(\chi_E\alpha\)
at \(\gamma\). For every \(d=\Sw_E\alpha<a\),
\begin{equation}\label{calc:267a}
\fitmath{.86\linewidth}{{\begin{aligned}
 S(\Pi,\tau_\alpha)&=2m+\max(u,2d),\\
 w(\Pi\times\tau_\alpha^\vee,\psi_F)
      &=\omega_{\rho\alpha^{-1}}(\gamma)^{-1}
                    w_E(\rho\alpha^{-1},\psi_E^\circ).
 \end{aligned}}}
\end{equation}
This gives the signed gamma comparison throughout
\eqref{calc:266b} after \eqref{calc:266a}.
\end{proposition}
\begin{proof}
The notation for \(S\) is that of \eqref{calc:248a}. No arithmetic inducing field is required for the compact calculation.

The case \(d<j\) is \eqref{calc:263a}. In the rest of the proof take
\(j\le d<a\), choose an ordinary coefficient \(c\) of
\(\alpha\) for \(\psi_E^\circ\) on grade
\(\lfloor d/2\rfloor+1\), and put
\begin{equation*}
\fitmath{.987\linewidth}{Z=z\varpi^{a-1},\qquad Q=Zc,\qquad v=v_EQ=m-d\ge a,
 \quad b=\lceil j/2\rceil,\quad
 \delta=2m-u=2k+1 .}
\end{equation*}
Thus \(Y=ZG\) in \eqref{calc:254a}, \(2v<\delta\), and the
valuation of \(Y-Q\) in \(L\) is \(2v\).
We use the original \(E\)-basis \(1,Y\) and \eqref{calc:263b}.
All field elements in blocks below mean multiplication
on \(E\) in the basis \(1,z\). The character of an
upper block \(X\) is \(\psi_a(\varpi X_{21})\), equal
on \(M_x\) to \(\psi_E^\circ(x/Z)\) by trace duality.
It kills \(\frP_2^{2a}\), by the entry ideals.

\proofstep{1}{Averaging the right translation}\hypertarget{proofstep:5466791}{} 

We use the vector and weighted Whittaker function \(W\)
of \eqref{calc:262a}. Replace it in both integrals by
\begin{equation*}
\fitmath{.987\linewidth}{W_Q(g)=\mathop{\mathrm{avg}}_{M\in M_Q+\frP_2^{a+v}}
                           W(g n_+(M)).}
\end{equation*}
The average is for additive Haar measure. It has right
invariance under \(n_+(\frP_2^{a+v})\) and
\(n_-(\frP_2^{a-v})\), even when \(a-v<0\).
For the latter use
\begin{equation}\label{calc:267b}
\fitmath{.86\linewidth}{n_-(D)n_+(M)=
 n_+(M(1+DM)^{-1})\,
 \diag((1+MD)^{-1},1+DM)\,
 n_-((1+DM)^{-1}D).}
\end{equation}
The lower factor has physical order at least
\(2(a-v)+\delta>m+1\) and acts trivially by \eqref{calc:263b}.
Both diagonal changes have physical order at least
\(2a=m+1\), with the ordinary repeated \(\gamma\)-law.
Their sum in the trace is \(DM-MD\) modulo
\(\frP_2^{2a}\). In this commutator \(M\)
can be replaced by \(M_Q\) modulo the same ideal,
so the trace vanishes against \(\gamma\) by cyclicity.
The first new block runs over the same averaging coset:
the inverse change uses \(-D\) and differences are
multiplied on both sides by chain units. Thus it
preserves Haar measure. This proves the invariance.

We use the column calculation of \eqref{calc:262a} with lower first
row in \(\frP_2^{a-v}\). It forces the last-column
block into \(\frP_2^{a+v}\) by the identical
two row depths there with \(k\) replaced by \(v\).
Right invariance removes the column on this box.
In particular its integration has positive real sign
and causes no residual character.

\proofstep{2}{The original angular integral}\hypertarget{proofstep:5468431}{} 

On the direct side the upper block moves left with
multiplier \(\psi_a(\varpi[gM]_{21})\). The unchanged
support gives \(g=M_e k_2\) modulo \(N_2\), with
\(e\in U_E^b,\ k_2\in1+\frP_2^a\). The phase
is \(\psi_E^\circ(ec)\), since the error has order
at least \(a+v\ge2a\). Thus up to positive volume
the answer is
\begin{equation}\label{calc:267c}
\fitmath{.86\linewidth}{I=\int_{U_E^b}\alpha(e)^{-1}\psi_E^\circ(ce)\,d^\times e .}
\end{equation}
All angular integrations use the same quotient cells
as in \eqref{calc:262a}. They have equal volume, since multiplication
on the right by the field units preserves the ordinary
subgroup and the quotient measure.
Extending to \(\OO_E^\times\) does not change
this integral. Multiplication by
\(U_E^{\lfloor d/2\rfloor+1}\) forces
\(e\in U_E^{\lceil d/2\rceil}\subset U_E^b\) by
orthogonality. It follows by Tate's formula that \(I\ne0\)
and its phase for unitary data is
\(\alpha(c)w_E(\alpha,\psi_E^\circ)\). We work first
with unitary labels and restore unramified twists at
the end.

\proofstep{3}{The dual angular integral and its sign}\hypertarget{proofstep:5469522}{} 

Put \(T=\Tr_{L/E}G=B/Z\) and
\(X=Y-Q,\qquad B'=B-Q,\qquad A'=A+QB-Q^2=-N_{L/E}X .\)
The \(E\)-orders of \(B',A'\) are \(v,2v\).
At zero column set \(h=gM_{A'}\) and
\(D=M_{A'}^{-1}(M-M_Q)\in\frP_2^{a-v}\).
Multiplication using the true \(E\)-linear field gives
\(P(g)n_+(M)M_X=\diag(I,h)n_-(D)n_+(M_{B'}).\)
The cost of inserting \(M_X\) is the scalar
\(\xi_0(X)^{-1}\chi_E(N_{L/E}X)^{-1}\) by \eqref{calc:263c},
since \(X\) has even valuation. We use \eqref{calc:267b} with
\(M_{B'}\), which also commutes with \(M_\gamma\).
The right lower and diagonal factors again act trivially.
The remaining upper block on the left is
\(M_{B'}(1+DM_{B'})^{-1}h^{-1}\).

By the fixed-first-vector argument of \eqref{calc:262a} take
\(h=M_e k_2\) in the same quotient as before. The
upper phase is \(\psi_E^\circ((T-c)e^{-1})\), since
the error has order at least \(a+v\). At
\(\diag(I,h)\) the value is the same
as at \(\diag(h,I)\) times
\(\psi_E^\circ(T(e-1))\). Indeed the diagonal entries
of \(M_G\) are \(0,T\), so this follows from \eqref{calc:263b}.
The two \(T\)-terms add to \(T\) modulo
\(\pp_E\) because
\(v_E(T(e+e^{-1}-2))\ge 1-j+2b\ge1.\)
The quadratic function at \(hM_{A'}^{-1}\) cancels
the ordinary law and \(\chi_E(e)\), leaving
\((\chi_E\alpha)(A')\alpha(e)^{-1}\). Inverting \(e\)
therefore gives \(\overline I\) times the constant
\(\psi_E^\circ(T)\) and the indicated field factors,
up to positive volume.

As in \eqref{calc:262a}, the functional equation sign replaces
\(A'\) by \(-A'=N_{L/E}X\). The central transport is
\begin{equation*}
\fitmath{.987\linewidth}{\omega_\Pi(\varpi)^m(\chi_E\alpha)(\varpi)^{-2m}
                  =\xi_0(\varpi^m)\alpha(\varpi)^{-2m}}
\end{equation*}
by \eqref{calc:258a}. By \eqref{calc:267c} and the Tate functional equation,
\(\overline I/I=\alpha(c)^{-2}w_E(\alpha^{-1},\psi_E^\circ)^2\),
also at even \(d\). Substituting \(X=\varpi^m\gamma(G-c)\)
gives the full phase
\begin{equation*}
\fitmath{.987\linewidth}{\xi_0(\gamma)^{-1}\alpha(\gamma)^2
 \psi_E^\circ(T)\,\xi_0(G-c)^{-1}
 \alpha\big(N_{L/E}(G-c)/c^2\big)\,
 w_E(\alpha^{-1},\psi_E^\circ)^2 .}
\end{equation*}
This is \eqref{calc:267a} by the quadratic upper scalar formula
used in \eqref{calc:258a}. Replacing \(\alpha\) by
\(\alpha(\nu\circ N_{E/F})\) for unramified unitary
\(\nu\) multiplies the result by
\(\nu(\varpi)^{-2m-2d}\), giving the stated Swan
in this interval. Both Euler factors equal one, so
unramified variation restores the full gamma identity.
\end{proof}

\subsection{Ratios outside the minimum and adjacent slopes}

\begin{proposition}[Lower scalar twists and the marked inverse]\label{calcs:E2.8}
Two supercuspidal representations of \(\GL_2(K)\)
of the same odd Swan \(u=2j-1\) and central character
are isomorphic if their full epsilon factors agree for
every scalar twist of Swan \(<j\).
Consequently, for any fixed ordinary presentation of
\(\tau_0\) and odd \(0<u<m\), the marked construction
gives the bijection \eqref{calc:269b} between rank-two
supercuspidals over \(E\) of Swan \(u\) and even-row
quartics minimized at \(\tau_0\) with value \(2m+u\).
If \(T=\Ind_{P/F}\chi\) corresponds to
\(\tau_0\), with break \(i\), \(m>4i\), and
\(u\le m-2i\), this yields the class bijection
\eqref{calc:269c}, independent of the embedding, test
presentation, and choice of minimizing test, with the
factor comparisons stated there.
\end{proposition}
\begin{proof}
Choose the additive character of \(K\) with conductor ideal
\(\pp_K\). Write \(\rho_1,\rho_2\) for the representations
in the first assertion and \(\omega\) for their common central
character. Equality of the full factors is equivalent to
equality of the centred values with the stated Swan, allowing
unramified variation.

We use the Kirillov models on \(C_c^\infty(K^\times)\) with
\(f(y)=W(\diag(y,1))\). The action of the upper
Borel is common. Write \(w\) for the permutation interchanging
the coordinates and \(n(x)\) for the upper unipotent.
On functions invariant under multiplication by \(U_K^j\)
the two actions of \(w\) agree. Indeed the local functional
equation for a single character takes the Mellin transform
of \(f\) to that of \(\omega(y)^{-1}(wf)(y)\) with the
inverse character and complementary exponent, up to the
common sign convention. For a single unit weight only its
dual contributes on the input, so equality follows by
Mellin inversion. The central character has height \(<j\)
by the odd quadratic type. For \(f_0={\bf1}_{\OO_K^\times}\)
the common \(w f_0\) is a nonzero constant times \(\omega(y)\)
on \(v_Ky=-u\) and zero elsewhere, by the unramified Mellin
identity with exponent \(u\).

For \(x\ne0,\ v_K x\le j-1\), apply
\(w n(x) w=n(1/x)\diag(-1/x,x)\,w n(1/x)\)
to \(f_0\). The rightmost \(n(1/x)f_0\) is invariant
under \(U_K^j\), so the two actions of \(w\) agree on
\(n(x)wf_0\). For \(v_Kx\ge j\), including zero,
this follows directly because \(2j-u=1\).
On the shell \(v_Ky=-u\) the functions \(\psi_K(xy)\)
span all locally constant functions by finite additive
Fourier inversion. Thus the two actions agree on that whole
shell. Diagonal translation gives every other shell, since
conjugation of the diagonal by \(w\) just interchanges its
entries. Bruhat decomposition now gives \(\rho_1\simeq\rho_2\).

\proofstep{1}{Injectivity of the compact construction}\hypertarget{proofstep:5475146}{} 

Fix \((E,\gamma,\chi_E)\) giving \(\tau_0\), and \(u<m\).
Equations \eqref{calc:254a}--\eqref{calc:258a} give an injection from isomorphism
classes of odd Swan \(u\) quadratic supercuspidals over \(E\)
into the compact quartic classes with minimum \(2m+u\)
attained at \(\tau_0\).
To see first that the image depends only on \(\rho\), use
conjugacy of extended maximal simple types for the relative
rank-two representation. Its group is
\(J_B=L^\times(1+\frP_B^j)\). The conjugacy carries
the relative chain to the relative chain up to translation.
Indeed the lattices stable under the compact subgroup are
precisely the fractional \(\OO_L\)-ideals, since it
contains \(\OO_L^\times\). Thus it transports also
the underlying \(F\)-chain and commutes with \(\gamma\).
By \eqref{calc:263b} the full group is \(J_B(1+\frP^m)\),
and \(H^1=(J_B\cap(1+\frP_B))(1+\frP^{m+1})\).
On \(J_B\) the prescription \eqref{calc:263c} extends to the relative
type character times \(\chi_E\circ\det_E\), using scalar
values at even valuation and the normalized overlap at odd
valuation, since \(1+\frP_B^j\) acts by scalars.

A chain translation of odd degree interchanges the two
corrected fixed lines of \eqref{calc:257a}. Their normalized overlaps
are identical on every element of \(J_B\) of odd degree.
Indeed such an element transports the first line to the
second by conjugation of the corrected operators with
coefficient \(\gamma\), and commutes with its own action.
Consequently the extension selected by \eqref{calc:263c} is carried
to the same extension even under an odd shift. The
uniqueness argument following \eqref{calc:263c} proves well-definedness.

For injectivity, \eqref{calc:258a} recovers \(\omega_\rho\) on
\(F^\times\) and on every \(\gamma+C\) with \(C\in F\).
Each negative-valuation \(C\) is realized by extending
the ordinary character on the true midpoint of the
corresponding height. For integral \(C\) the quotient
by \(\gamma\) belongs to \(U_E^m\), on which
\(\omega_\rho\) is trivial. Every nonzero element of \(E\)
is a ground multiple of \(1\) or of a \(\gamma+C\).
This recovers the whole central character. Equation \eqref{calc:263a}
now recovers every lower scalar factor of \(\rho\), so
the first assertion proves injectivity.

\proofstep{2}{Determinant precision and Bruhat support}\hypertarget{proofstep:5477501}{}  In \eqref{calc:258a} the bound \(d>2h\) uses \(2m-u>m\) when \(2h<m\) and \(4h-u>2h\) otherwise. Thus the determinant correction uses no choice of middle value. For \(u=2j-1<m\), \eqref{calc:263a} changes the lower factor at exactly the heights \(<j\) required in the first assertion. The determinant term of a grade-\(j\) increment is invisible, including when \(j=1\). In the first assertion the fixed central character kills \(U_K^j\) because the scalar increment has matrix grade \(2j>u\). The two uses of this subgroup in the Bruhat calculation are precisely \(j-v_K x\ge1\) for the rightmost translate at zero valuation and \(j+v_K x-u\ge1\) for the translate on the shell of valuation \(-u\). They cover consecutive ranges. If two outputs agree, the central character and all of \eqref{calc:258a} recover the values on the ground field and on \(\gamma+C\) as above, so one has equality of the lower factors before applying the first assertion.

For the change of chain parity in \eqref{calc:269b}, take a unit vector \(v\) on the first line and normalize the representation by an unramified twist to be unitary. An odd element \(g\) takes it to a unit vector on the second, on which its matrix coefficient is \(\langle\Lambda(g)^2v,\Lambda(g)v\rangle=\langle\Lambda(g)v,v\rangle\). This calculation applies to each odd \(g\) separately. Undo the twist on both sides. For transport of the relative group, a corresponding multiplier \(M'\) satisfies \(M'M^{-1}\in1+\frP^{m+1}\) since \(M^{-1}\) shifts the entire chain by minus the valuation of \(M\). For a relative generator \(1+X\) the difference gains at least \(m+1+j\), so its quotient belongs to the same scalar subgroup. Reversing the change proves group equality. In particular the argument uses the field-extension value on odd multipliers even when the two fields are nonisomorphic.

\proofstep{3}{Transport to an arbitrary ordinary presentation}\hypertarget{proofstep:5479431}{} 

In fact this injection is onto. For any fixed ordinary
presentation of \(\tau_0\), one obtains the bijection
\begin{equation}\label{calc:269b}
\fitmath{.86\linewidth}{{\{\rho\text{ over }E:\Sw\rho=u\}
      \longleftrightarrow
  \{\Pi:\min_\tau S(\Pi,\tau)=S(\Pi,\tau_0)=2m+u\}.
       }}
\end{equation}
Both sets are of supercuspidal classes, the right side
in the even row at minimum scalar Swan \(2m\) with
trivial unramified stabilizer. The hypotheses are
\(0<u<m\), both \(u,m\) odd. The transport below does
not require an isomorphism of the two compact fields.

Begin with a quartic on the right. Equations \eqref{calc:247a},
\eqref{calc:254a}--\eqref{calc:255a} and \eqref{calc:257a} give a presentation and \eqref{calc:263a}
allows the test in it to be exactly \(\tau_0\). We use
unprimed notation for this presentation, and primes
for the prescribed one. Conjugate the quadratic extended
types to equality. Their chains coincide up to translation
by the lattice argument above, and trace duality on
\(1+\frP_2^a\) gives
\begin{equation*}
\fitmath{.987\linewidth}{M_{z'}-M_z\in\frP_2^{a+1},\qquad
 M_{x'}-M_x\in\frP_2^{a+v_E x}
     \quad(x=x_0+x_1z,\ x'=x_0+x_1z').}
\end{equation*}
The second assertion uses opposite valuation parities.
One can work in companion bases with the same first
vector, since their change belongs to \(1+\frP_2^a\)
and preserves the common quadratic type. In particular
the two field labels on close multipliers differ by
the actual common ordinary character of their quotient.

In \eqref{calc:254a} replace \(A(z),B(z)\) by \(A(z'),B(z')\)
using the same affine polynomials, to obtain \(L',Y',G'\).
The field and chain assertions there apply with unchanged
weights. On the two blocks of the quartic space the change
of each multiplication matrix gains \(2a=m+1\) relative
physical grades. This holds for every \(E\)-matrix changed
entry by entry, using the offsets \(0,\delta\). It also
holds for the matrices of multiplication by every
\(x+yY\) changed to \(x'+y'Y'\), by the two columns
of \(M_Y\) and the opposite valuation parities over \(E\).
In particular both full groups \(J\) in \eqref{calc:263b} are equal,
and so are the two \(H^1\)'s. The two repeated ordinary
laws on \(1+\frP^{m+1}\) coincide, as do the
corrected grade-\(m\) operators, because the coefficient
difference has physical order at least \(1-m\).

Extract the character on \(L'^\times\) by even scalars
and odd overlaps as in \eqref{calc:263c}, dividing by
\(\chi_{E'}\circ N_{L'/E'}\). This is a character. Indeed
each primed multiplier differs from the corresponding old
one by a factor in \(1+\frP^{m+1}\) acting by a
scalar. Thus the even action is scalar and the square
identity and multiplicativity of \eqref{calc:257a} still apply.

It remains to check the ordinary prescription on
\(1+\frP_{B'}^j\). This group is generated by
the two diagonal unit groups and the two elementary
off-diagonal groups at their respective entry depths,
by Gaussian elimination with a unit first pivot.
On a diagonal unit the ordinary correction from the
change of matrix is precisely the quotient of the
quadratic labels just calculated. On a single off-diagonal
element the correction has zero repeated trace and both
determinants are one. Finally
\begin{equation*}
\fitmath{.987\linewidth}{\psi_{E'}^\circ(\tr_{E'}(M_{G'}X'))
       =\psi_E^\circ(\tr_E(M_G X))
                         \qquad(X\in\frP_B^j).}
\end{equation*}
Indeed products and inverses of field multipliers
respect the affine identification to relative precision
\(a\), by the matrix estimate and evaluation on the first
basis vector. The diagonal terms in \(M_G X\) have
\(E\)-order at least \(\lceil(j-u)/2\rceil\).
The additive character evaluates the coefficient of
\(z\) after multiplication by \(z\), so the error is
trivial since \(a+\lceil(j-u)/2\rceil\ge1\).
This also proves the ordinary restriction of the extracted
character on \(U_{L'}^j\). It is therefore an allowed
relative type label for \(G'\). Reconstruction by \eqref{calc:263b}--\eqref{calc:263c}
gives the original extended quartic type. This proves \eqref{calc:269b}.

\proofstep{4}{Independence of choices in the induced range}\hypertarget{proofstep:5483730}{} 

Let \(T\) correspond to \(\tau_0\), with \(T=\Ind_{P/F}\chi\)
and \(m>4i,\ u\le m-2i\). Then \eqref{calc:259e}, with \eqref{calc:265a} at
equality, gives a bijection between the compact classes
of \eqref{calc:269b} and the wild-irreducible quartics of
Swan \(2m\) in \eqref{calc:253a},
\begin{equation}\label{calc:269c}
\fitmath{.86\linewidth}{\{\Pi:\min_\tau S(\Pi,\tau)=S(\Pi,\tau_0)=2m+u\}
      \longleftrightarrow
  \{Y:S(Y,T)=2m+u\}.}
\end{equation}
It is independent of the embedding, the ordinary labels
representing the same test, and the choice of minimizing
test. It preserves the determinant, every signed standard
twist, all pair Swans, and the signed pair factors in the range \eqref{calc:268a}.

For the logical order, first retain \eqref{calc:269b}
with the mark fixed. The compact calculation
\eqref{calc:267a} uses \eqref{calc:263a} at \(d<j\).
On the arithmetic side use \eqref{calc:264a} in the strict
range and Proposition~\ref{calcs:E3.6} at equality, then
\eqref{calc:266a} and Proposition~\ref{calcs:E3.8}.
These are calculations for one ordinary presentation.
In particular the reference to Theorem~\ref{thm:signs}
after \eqref{calc:264b} concerns a later application.
We use none of its assertions to pass from the fixed
presentation to \eqref{calc:269c}.

Indeed fix one ordinary presentation. The bijections
\eqref{calc:269b}, local rank two over \(E=P\), and \eqref{calc:253b} compose
to give the assertion, with an intervening involution
at equality. The sign defining the involution is intrinsic
for the fixed presentation. In \eqref{calc:265b} the leading norm of
\(G\) is the determinant of the ordinary matrix modulo
its next valuation. It is unchanged on conjugating an
extended relative type, since the ordinary coefficient is
determined modulo \(\frP_B^{1-j}\) by trace duality.
It is also unchanged on unramified twisting. The factor
comparisons have already been proved.

Now the determinant, signed standard twists and signed
minimizing pairs separate the compact classes in this
set by the first assertion, \eqref{calc:269b} and \eqref{calc:263a}. Thus for each fixed \(Y\)
the inverse is forced by these identities alone. This
proves independence of all the choices for a fixed
minimizing test, and bijectivity gives the same assertion
in the forward direction. For another minimizing test
the two sets in \eqref{calc:269c} coincide with the old ones by
\eqref{calc:248a}, \eqref{calc:249a} and the common rank-two conductor formula.
The new test is induced from the same field by \eqref{calc:264b},
including the endpoint case of \eqref{calc:265a}. The identical
separation argument applies. In particular the ambiguity
of the unramified sign is resolved on classes.
\end{proof}

\begin{proposition}[Compact pair ratios outside the marked coefficient class]\label{calcs:E2.9}\label{calc:270}
Assume \(u<m\) in \eqref{calc:263a}, and let the
ordinary test coefficient be represented by
\(f_{\rm test}=f-\varpi(Q_0+Q_1W)\), with
\(0\le v=v_E(Q_0+Q_1z)<a\). On
\(U_E^{a-v}\), form the character
\(\theta(e)=\chi_E(e)/\Lambda'(M_e)\) in the common
companion coordinates, choosing the representative as in
the proof. Then
\[
 \frac{w_F(\Pi\times\tau'^\vee)}
      {w_F(\tau_0\times\tau'^\vee)^2}
 =\omega_\rho(\gamma)^{-1}
   \frac{w_E(\rho\theta,\psi_E^\circ)}
        {w_E(\theta,\psi_E^\circ)^2},
\]
for any extension of \(\theta\) to \(E^\times\).
The compact pair Swan is \(2m+2d\), where \(d=m-v\).
\end{proposition}
\begin{proof}
Assume \(u<m\) in \eqref{calc:263a}, put \(m=2a-1,\ u=2j-1\), and
write \(\psi^\circ=\psi_E^\circ\). Let \(\tau'\) have the same
odd Swan \(m\) and normalized quadratic uniformizer \(z'\)
with polynomial
\begin{equation*}
\fitmath{.987\linewidth}{f_{\rm test}(W)=f(W)-\varpi(Q_0+Q_1W),\qquad
 Q=Q_0+Q_1z,\quad Q'=Q_0+Q_1z',\quad 0\le v=v_EQ<a .}
\end{equation*}
Write \(\Lambda'\) for its extended character. Put
\begin{equation*}
\fitmath{.987\linewidth}{Z=\varpi^{a-1}z,\quad c=Q/Z,\quad d=m-v,\quad
 l=a-v,\quad b=\lceil j/2\rceil,\quad
 X=Y-Q,\quad N=1-B/Q-A/Q^2=N_{L/E}(X)/Q^2.}
\end{equation*}
In the common companion coordinates define
\(\theta(e)=\chi_E(e)/\Lambda'(M_e)\) on \(U_E^l\).
The multiplier \(M_e\) there differs from the corresponding
test multiplier in degree at least \(l+v=a\). This uses the
degree \(v+1\) difference of the uniformizer matrices.
Thus \(\theta\) is a character. As \(v_E B\ge a+1,\ v_E A=\delta\ge2a+1\),
we have \(N\in U_E^l\). We use the freedom to choose \(Q\)
modulo \(\pp_E^a\) so that \(-c\) is an ordinary
coefficient of \(\theta\), as justified below. Then
\begin{equation}\label{calc:270a}
\fitmath{.86\linewidth}{{\frac{w_F(\Pi\times\tau'^\vee)}
      {w_F(\tau_0\times\tau'^\vee)^2}
 =\psi^\circ(\Tr_{L/E}G)
     \xi_0(\varpi^{-m} X)^{-1}\theta(N)^{-1}.
 }}
\end{equation}
Equivalently this equals
\begin{equation}\label{calc:270b}
\fitmath{.86\linewidth}{\omega_\rho(\gamma)^{-1}
   \frac{w_E(\rho\theta,\psi^\circ)}{w_E(\theta,\psi^\circ)^2},}
\end{equation}
for any extension of \(\theta\) to \(E^\times\).
Indeed
\(\varpi^{-m}X=\gamma(G-c)\), and \(-c\) is then an
ordinary coefficient for \(\theta\). We apply the upper scalar
formula over \(E\). The compact pair Swan is \(2m+2d\).

\proofstep{1}{Choosing an ordinary test representative}\hypertarget{proofstep:5488400}{} 

We use field elements also for their multiplication matrices
and put
\begin{equation*}
\fitmath{.987\linewidth}{H=\varpi e_{12},\quad V=1+Q_1H,\qquad
 \kappa(M)=\psi_a(\tr(HM)).}
\end{equation*}
Then \(z'=z+QH,\ Q'=QV,\ \kappa(M_x)=\psi^\circ(x/Z)\).
On \(U_E^a\), \(\theta(1+t)=\psi^\circ(-ct)\).
Changing \(Q\) by \(\pp_E^a\) changes the test
companion in degree at least \(a+1\). As in \eqref{calc:263a} this
keeps its group and actual character fixed, hence preserves
\(\theta\). Choose the change to make \(-c\) ordinary
on \(U_E^{\lfloor d/2\rfloor+1}\). Indeed \(l\le\lceil d/2\rceil\),
and trace duality gives the necessary change of \(c\) in
\(\pp_E^{1-a}\). Hereafter use that choice in \eqref{calc:270a}.
For unitary labels the integral
\begin{equation}\label{calc:270c}
\fitmath{.86\linewidth}{I=\int_{U_E^{\max(b,l)}}\theta(e)\psi^\circ(ce)\,d^\times e}
\end{equation}
is nonzero. Extending to all units does not change it, since
averaging the indicated ordinary subgroup cuts the support
to \(U_E^{\lceil d/2\rceil}\), contained in both groups.
We now use the nonzero Tate factor. The same holds with \(l\)
alone in place of \(\max(b,l)\).

\proofstep{2}{Weighted translation and column displacement}\hypertarget{proofstep:5489619}{} 

We use the weighted Whittaker function of \eqref{calc:262a} and the
true \(E\)-linear action of \eqref{calc:263a}. With \(P=\frP_2\)
replace \(W\) in both integrals by
\begin{equation*}
\fitmath{.987\linewidth}{W_Q(g)=\operatorname{avg}_{R\in P^{a+v}}
           \kappa(-R) W(g n_+(Q+R)).}
\end{equation*}
The right laws on \(n_+(R)\), \(n_-(D)\), and
\(\diag(k,1)\), for \(R\in P^{a+v},\ D\in P^l,\ k\in1+P^a\), are respectively
\(\kappa(R),\qquad \kappa(-Q D Q),\qquad \Lambda'(k).\)
For the lower law use \eqref{calc:267b}. The two diagonal traces
cancel as there, and the lower factor has physical order
at least \(\delta+2l>m\). The new upper argument is
\(Q+R-QDQ\) modulo \(P^{2a}\), which gives the stated
weight by the same measure-preserving change. For the
diagonal law the argument changes to \(k(Q+R)\), giving
the extra factor \(\kappa((k-1)Q)\), precisely the
difference of the two ordinary coefficients.

On the direct side \eqref{calc:262a} gives \(g=e k,\ e\in U_E^b\)
modulo the upper group. The average in \(R\) gives
\(\kappa((e-1)R)\), forcing \(e\in U_E^l\). This follows
by trace duality since \((e-1)H\) has grade \(v_E(e-1)+1\).
Thus the answer is \eqref{calc:270c} times positive volume.

On the dual side the first-row lower-block pairing in
\eqref{calc:262a} now forces the column to
\begin{equation*}
\fitmath{.987\linewidth}{C=Q'-Q=Q Q_1H
             \quad\text{modulo the last column of }P^{a+v}.}
\end{equation*}
Indeed for \(D=e_1 r\), the new lower phase is
\(\psi_a(-\varpi Q_1 r Q e_1)\), while translating
the column \(x e_2^t\) gives \(\psi_a(-r x)\).
The upper right law is trivial on last-column errors.
After fixing \(C\), right multiplication of \(g\)
by \(k\in1+P^a\) causes only the last-column shift
\((k-1)C\in P^{a+v}\) and the law \(\Lambda'(k)\),
which cancels the test. Hence entire quotient cells
can be computed at one representative.

\proofstep{3}{Stationarity on the dual side}\hypertarget{proofstep:5491592}{} 

Put
\begin{equation*}
\fitmath{.987\linewidth}{S=B-Q,\quad K=A+Q'S,\quad T=1-SK^{-1}C,\qquad
 K_R=K+RS,\quad T_R=1-SK_R^{-1}(C+R).}
\end{equation*}
The exact block elimination after insertion of the
\(L\)-multiplier \(X\) is
\begin{equation*}
\fitmath{.987\linewidth}{P(g)n_+(Q'+R)M_X
   = n_+(S(gK_R)^{-1})
       \diag(T_R,gK_R)
                    n_-(K_R^{-1}(C+R)).}
\end{equation*}
The last lower factor is trivial on the vector. Its
quadratic grade is nonnegative and \(\delta>m\).
Insertion costs \(\chi_E(Q^2N)^{-1}\xi_0(X)^{-1}\)
since \(v_L X=2v\) is even. For the estimates use
\begin{equation*}
\fitmath{.987\linewidth}{K=-(Q')^2V^{-1}(N+J),\quad
 J=Q^{-1}(V-1)Q^{-1}A\in P^{\delta-v},\qquad
 T=V^{-1}\pmod{P^{\delta-v}} .}
\end{equation*}
The latter follows from
\(T=1+S(N+J)^{-1}Q^{-1}(V-1)\).
Thus \(K\) translates the chain by \(2v\),
\(T_R-T\in P^a\) and \(K^{-1}K_R\in1+P^a\).
The fixed-first-vector support in \eqref{calc:262a} now gives
\(h=gK=V^{-1}e k,\ e\in U_E^b\) modulo the upper group.
We can take \(k=1\) by the preceding cell invariance.

Relative to \(R=0\), the varying phase is
\(\psi_a(\tr(RF))\), with
\(FK=(z-TzT^{-1}-Sh^{-1}H)S-HK .\)
Indeed the two ordinary diagonal changes are
\(-T^{-1}SK^{-1}RT\) and \(K^{-1}RS\).
The upper block changes by \(-SK^{-1}RS h^{-1}\)
and the weight contributes \(-H\). Products of
two diagonal changes have grade at least \(2a\);
the corresponding upper remainders have grade at least
\(2a+v\). Using \(v_E B\ge a+1\), the estimates just
given and the exact identity
\(z-V^{-1}zV+QH-HQV=0\)
gives
\(FK\equiv Q(e^{-1}-1)HS\pmod {P^{a+v+1}} .\)
Since \(Q,S\) translate by \(v\), trace duality for
\(P^{a+v}\) forces exactly \(e\in U_E^l\). Thus the
original and dual angular domains coincide.

\proofstep{4}{Endpoint cancellations and normalization}\hypertarget{proofstep:5493426}{} 

In the quartic diagonal action the upper correction
at \(TV\) is given by
\begin{equation*}
\fitmath{.987\linewidth}{TV-1\equiv -A Q^{-2}N^{-1}(V-1)
                                      \pmod {P^{2a}} .}
\end{equation*}
The discarded \(J\)-term has grade at least \(\delta\).
On the test side
\(g=-V^{-1}e(N+J)^{-1}V (Q')^{-2}.\)
The inverse test character contributes the ordinary
correction \(+\tr(z' V^{-1}JN^{-1}V)\)
inside \(\psi_a\). This cancels the previous trace
against \(z\) by cyclicity, since \(z'-z\) has grade
\(v+1\), \(V-1\) has grade at least \(v\), and
\(\delta>2a\). For \(x=x_0+x_1z\in U_E^l\) there is
also the exact identity
\begin{equation*}
\fitmath{.987\linewidth}{\tr\big(z'(V^{-1}xVx^{-1}-1)\big)
       =-\varpi^2Q_0Q_1x_1^2/N_{E/F}(x).}
\end{equation*}
The commutator has grade at least \(a\) and the
trace has ground valuation at least \(2+v+2\lfloor l/2\rfloor \ge a+1\). Thus \(\Lambda'(V^{-1}xV)=\Lambda'(x)\)
on this whole domain, including at \(N\).

Both copies of \(V^{-1}\) on the quartic side supply
\(\psi_a(-2\varpi Q_1)\). The upper phase
\(\kappa(S e^{-1}V)=\psi^\circ((\Tr G-c)e^{-1})\)
and the diagonal correction
\(\psi^\circ(\Tr G\,(e-1))\) combine as in
\eqref{calc:267a} to give \(\psi^\circ(\Tr G-ce^{-1})\).
The variable unit sum is therefore \(\overline I\)
after inversion. Restoring the central powers and JPSS
sign exactly as in \eqref{calc:262a}, the quartic factor is
the right side of \eqref{calc:270a} times
\begin{equation}\label{calc:270d}
\fitmath{.86\linewidth}{\psi_a(-2\varpi Q_1)
     \chi_E(\varpi^{-m}Q)^{-2}
     \Lambda'(\varpi^{-m}Q')^2\,
                       \overline I/I .}
\end{equation}
To identify \eqref{calc:270d}, use the quadratic row calculation
of Lemma~\ref{calcs:A2.2}
with difference element \(-\varpi Q\). The inverse
column lies in \(-\varpi Q\,U_E^l\). At its cell
\(x\in U_E^l/U_E^a\), the Fourier phase is
\(\kappa(-Qx)\). The test argument factors as
\begin{equation*}
\fitmath{.987\linewidth}{(-\varpi Q x)^{-1}
       = V(V^{-1}x^{-1}V)(-\varpi Q')^{-1}.}
\end{equation*}
The two unit characters give \(\theta(x)^{-1}\) by
the commutator identity, and the upper phase is
\(\psi_a(-\varpi Q_1)\). For \(v=0\) there is one cell. In all cases the
ordinary correction on multiplying its representative on
the left by \(k\in1+P^a\) cancels the Fourier variation.
In fact its coefficient is
\(z-Vz'V^{-1}=-HQ\) by the displayed identity with
\(V\), whereas the Fourier
multiplier is \(\kappa(-Qx(k^{-1}-1))\). The sum of
the exponents vanishes since \(x-1\in\pp_E^l\), \(a+v+l=2a\), and \(k+k^{-1}-2\in P^{2a}\). Thus the angular
phase is that of \(\overline I\). Squaring removes
the central signs, and the additive-character transport
restores \(\varpi^{-m}\) at both field arguments.
Since \(\operatorname{ph}(\overline I)^2=\overline I/I\),
the square is exactly \eqref{calc:270d}. This proves \eqref{calc:270a}.
The single determinant degree, or \eqref{calc:248a}, gives the Swan.
Unramified variation removes the unitary restriction.

\proofstep{5}{Varying the first quadratic label}\hypertarget{proofstep:5496619}{} 

For any \(\lambda\) of height \(<a\) write
\(J_N(\lambda)=w_F(\tau_\lambda\times(\tau')^\vee,\psi_F)\).
The unsquared row calculation just used gives
\begin{equation}\label{calc:270e}
\fitmath{.86\linewidth}{{\lambda(\gamma)J_N(\lambda)/J_N(1)
             =w_E(\theta\lambda,\psi^\circ)/w_E(\theta,\psi^\circ).
       }}
\end{equation}
Indeed the sign in the equal-rank functional equation
is on the second input, hence fixed. The changed field
factor is \(\lambda(-\varpi^{-m}Q)^{-1}\). The remaining
change is the ratio of the two integrals on \(U_E^l\)
with phases \(\psi^\circ(-cx)\) and multiplicative
terms \((\theta\lambda)(x)^{-1}\) and \(\theta(x)^{-1}\).
Each is the unit integral of Tate's formula on the shell
\(-c\OO_E^\times\), since averaging \(U_E^a\)
cuts the unit variable to \(U_E^{d+1-a}=U_E^l\)
for both characters. The ratio of the Tate prefactors
is \(\lambda(-c)^{-1}\), with \(\gamma c=\varpi^{-m}Q\).
This proves \eqref{calc:270e} even when the full midpoint of the
varied character has changed. In particular for \(d>u\),
rank-two stability against \(\theta\) in \eqref{calc:270b} yields
the exact product \(J_N(1)J_N(\omega_\rho)\).

\proofstep{6}{Common support and signs}\hypertarget{proofstep:5497865}{} We verify the comparisons in \eqref{calc:267a} and \eqref{calc:270a}--\eqref{calc:270e}. 

These computations use the support and weighted chart of \eqref{calc:262a} and the action \eqref{calc:263b}, \eqref{calc:263c}. Together they cover the nonminimizing tests of the same depth when \(u<m\). With the common presentation one has \(j\le d<a\) and \(a\le v=m-d\); with distinct ordinary characters \(a\le d\le m\) and \(0\le v<a\). In both cases \(2v<\delta\), \(X\) has even valuation \(2v\), and \(u/2<d\), precisely the strict inequality for the relative quadratic formula. In \eqref{calc:270b} an extension of \(\theta\) has the same height and ordinary coefficient because \(l=a-v\le\lceil d/2\rceil\); two extensions agree at \(N\). The bound for replacing \(Q\) is exact since \(a-m=1-a\).

For the support, the trace annihilator of \(P^h\) for \(\psi_a\) is \(P^{2a+1-h}\) by the two off-diagonal entry ideals. Thus both the direct test \((e-1)H\) and the dual test \(F\) select \(v_E(e-1)\ge a-v\) in the preceding localization calculations. Indeed multiplication by \(Q,S\) adds \(v\) on either side and \(K\) adds \(2v\). In the expansion of \(FK\), use \(H V=V H=H\) and \(V^{-1}=1-Q_1H\). After using \(z-V^{-1}zV=HQV-QH\), the ostensibly large terms \(HQVS-HK\) give exactly \(-HA\) of grade \(\delta+1\); the \(B\)-term in \(S h^{-1}HS\) has grade at least \(a+v+2\). This proves the claimed congruence, including \(v=0\). The choice of first column in the quadratic calculation is \(e_{\rm col}=-\varpi Q\) because the coefficient of the linear term in the monic polynomial is minus the matrix trace. In particular the change \(z-Vz'V^{-1}=-HQ\) has the indicated sign. The commutator trace follows by \(H^2=0,\ HzH=\varpi H\) and \(x^{-1}=\bar x/Nx\).

In \eqref{calc:267a} both tests of \(e\) are vacuous beyond \(U_E^b\), since \(a+v\ge2a\). In both calculations the stationary unit subgroup contains \(U_E^{\lceil d/2\rceil}\), since \(d\ge j\). In \eqref{calc:270e} one must use \(U_E^a\) to isolate the common support before taking the two Tate integrals. The sign of the functional equation there depends on the unchanged second input. The factor \(\lambda(-\varpi^{-m}Q)^{-1}/\lambda(-c)^{-1}=\lambda(\gamma)^{-1}\) then fixes the individual sign, without choosing a square root.

The direct volume cancels the same quotient volume on the dual side by right translation. The column box, also when translated, has self-dual volume \(q^{-v}\) by the two column depths in \eqref{calc:262a} with \(v\) replacing \(k\). There is no odd overlap. The dual determinant has valuation \(-2v\), so including the two normalizations of \eqref{calc:262a} the positive factor is
\(q^{(2v+4-8a)(s-1/2)}=q^{(2m+2d)(1/2-s)} .\)
This checks the Swan independently of the phase and of the distance formula.
\end{proof}

\begin{lemma}[Adjacent split slopes in the recursive chart]\label{calcs:E2.10}\label{calc:255uv}
For the induced minimizing mark of least break \(i\), put
\(L=m-2i\), \(R=u/2\), and suppose \(m\le u<2m\),
\(2L<u\). Work at a sufficiently large scale with
\(D=(R+L)/2=k-1/4\) for an integer \(k\). Write
\[
 S_1=R+1/2=2k-L,\quad S_2=R-1/2=2r,\quad
 2m-u=2\nu+1 .
\]
Thus \(v_1=m-S_1=\nu\), \(v_2=m-S_2=\nu+1\).
We take \(\nu,r>1\). Moving the relative trace
coefficient to order \(\nu\) splits the recursive
quartic exactly as \(\Phi=f_1f_2\), where
\(f_i=f-\varpi Q_i\) and \(v_EQ_i(z)=v_i\).
With the genuine quadratic source labels specified in
the proof, the product of their signed pair ratios is
the same recursive-chart expression as at the nonsplit
polynomial. Thus the low character comparison specializes
with the compact angular factors retained, including
the boundary \(u=m\).
\end{lemma}
\begin{proof}
The calculation takes place over a field with these indices.
Indeed \(4D=u+2L\) is odd. If a dilation is needed, use
\(7^a\) with \(a\) arbitrarily large and
\((-1)^a\,4D\equiv3\bmod 4\) before scaling.
The residue degree needed for the roots of unity is odd,
since the order of \(2\) modulo \(7\) is three and the
successive kernels have order seven. The argument below is internal to the enlarged field.
It includes \(u=m\), when \(v_2=a=(m+1)/2\). Write \({\sf A},{\sf B}\) for the two affine polynomials of \eqref{calc:254a}, to distinguish them from the arithmetic data. Keep \({\sf A}\) of order \(2\nu+1\), and vary \({\sf B}\) from the value of order \(\ge\nu+1\) to order \(\nu\) by changing the trace. We prove the split calculation needed for the low character law, with the actual field actions in place of a formal relative line.

\proofstep{1}{Splitting the recursive quartic}\hypertarget{proofstep:5502188}{}  For the moving coefficient of order \(\nu\), the quartic \(\Phi\) of \eqref{calc:254a} splits as \(f_1 f_2\), with \(f_i=f-\varpi Q_i,\ v_E Q_i(z_E)=v_i\). Indeed, in \(E\) solve
\begin{equation}\label{eq:calculation-87}
\fitmath{.86\linewidth}{Q_1 Q_2=-{\sf A},\qquad
             Q_1+Q_2-\varpi Q_{11}Q_{21}={\sf B},}
\end{equation}
where \(Q_{i1}\) is the linear coefficient. Substitute \(Q_2=-{\sf A}/Q_1\) in the second equation and iterate for \(Q_1\) starting at \({\sf B}\). The inverse term gains one grade on differences since \(v_2-v_1=1\), and the slope-product term gains at least as much since it has order \(\ge v_1+v_2\) with the same relative difference bound. This is a contraction. Affine division of the product by \(f\) proves the claimed exact factorization.

We use the two genuine quadratic sources \(T_i\) with coefficients \(\gamma_i=\varpi^{-a}z_i\) at these polynomials and choose their labels \(\Lambda_i\) with
\begin{equation*}
\fitmath{.987\linewidth}{\mathcal{Q}_i(x)=\mathcal{Q}_0(x)
                                  \quad (v_E x\ge r+1).}
\end{equation*}
Here \(2r+2+\nu=m+1\) and \(2r+2\ge a\), so this is
the character prescription proved just after
\eqref{eq:calculation-313}, with starting grade \(r+1\)
and precision \(\nu\). Extend arbitrarily. For \(\nu+1=a\) the second source can therefore still have this prescribed polynomial and normalized label even though it is in the original ordinary group.

\proofstep{2}{Product of the split label actions}\hypertarget{proofstep:5503625}{}  Work with the four coordinates \(1,b,b_y,b b_y\), writing \(b_y=f(b)/\varpi\) to avoid confusion with other variables. The weights in \(E\)-units are \(0,1,\delta/2,1+\delta/2\). In the split algebra put \(b=(z_1,z_2)\). Write \(x=x_0(b)+x_1(b)b_y\), and \(\widetilde x=x_0(z_E)+x_1(z_E)Y\) in the auxiliary quadratic algebra of \eqref{calc:254a}, allowing it to split. We use
\begin{equation*}
\fitmath{.987\linewidth}{t_x=\tr_{L/E}\widetilde x,\qquad
        n_x=N_{L/E}\widetilde x}
\end{equation*}
with \(L\) here the auxiliary algebra. For
\(v_E x_0,\ v_E x_1+\nu\ge r+1\) the following expression gives the product of the two labels at \(1+x\):
\begin{equation}\label{eq:calculation-88}
\fitmath{.86\linewidth}{\psi_F(\tr(\varpi^{-a}b\,x))\,
             \chi_E(1+t_x+n_x)\psi_F(-\Tr_{E/F}(\gamma t_x)).}
\end{equation}
At the original nonsplit polynomial it gives precisely the quartic label there, by \eqref{calc:255a}, \eqref{calc:254b}. More generally at the nonsplit polynomial it suffices that the two weighted orders are \(>R/2\), by the recursive grade of \eqref{calc:255a}.

To check the split calculation return the two affine coordinates of \(x\) on the factors to \(E\), calling them \(u_i\). They agree with \(x_0+x_1 Q_i\) to order \(\ge r+1+\nu\) by the affine products. Thus \(u_1+u_2-t_x\) has that same bound by \eqref{eq:calculation-87}, and \(u_1u_2-n_x\) has order \(\ge2r+2+\nu>m\). The trace error is already ordinary, since \(r+1+\nu\ge a\); its contribution to the field action cancels the additive correction, with the denominator error killed by \(2r+2+\nu>m\). Multiplying the two prescribed normalized laws now proves \eqref{eq:calculation-88}. In particular \eqref{eq:calculation-88} is regular in the moving polynomial without extracting either quadratic factor.

\proofstep{3}{Normalizing the angular term}\hypertarget{proofstep:5505510}{}  We give details of the normalization of the equal-rank calculation used here. For two quadratic fields numbered \(i,j\) put
\begin{equation*}
\fitmath{.987\linewidth}{f_j=f_i-\varpi Q,\quad v=v_{E_i} Q(z_i),\quad S=m-v,
      \qquad c=Q(z_i)/(\varpi^{a-1}z_i).}
\end{equation*}
Suppose \(1\le v\le a\), and the normalized values agree above \(S/2\) in the affine coordinates. Write \(g_j\) for the monic of \(\gamma_j\), and similarly \(g_i\). Then the signed factor with second input dual is
\begin{equation}\label{eq:calculation-89}
\fitmath{.86\linewidth}{\psi_F\big(2\Tr\gamma_i-2\Tr\gamma_j\big)
           \Lambda_i(g_j(\gamma_i))^{-1}\Lambda_j(g_i(\gamma_j))
                \,\mathcal{I}_{ij}.}
\end{equation}
Here \(\mathcal{I}_{ij}=1\) for odd \(S\). For \(S=2r\) it is a normalized sum over the one residue grade \(r\). Explicitly, write \(x_i=x_0+x_1z_i,\ x_j=x_0+x_1 z_j\), \(D_x=M_i(x_i)-M_j(x_j)\) in the companion bases. Its summands are
\begin{equation}\label{eq:calculation-90}
\fitmath{.86\linewidth}{\frac{\mathcal{Q}_j(x)}{\mathcal{Q}_i(x)}
           \psi_F\big(-\tr_F(\gamma_j D_x M_j(x_j))\big).}
\end{equation}
The quadratic polar is nondegenerate, given by the leading coefficient of \(c\) in the Tate pairing.

Indeed on grade \(\ge a-v\) in the positive-distance formula, and on units for the common group, let \(\theta=\Lambda_i/\Lambda_j\) read on the first field multipliers. Whenever \(x\) has order \(\ge\lceil S/2\rceil\), the matrix difference \(D_x\) has order \(\ge v+v_E x\ge a\). Therefore
\begin{equation*}
\fitmath{.987\linewidth}{\theta(1+x_i)=\frac{\mathcal{Q}_i(x)}{\mathcal{Q}_j(x)}
    \psi_{E_i}^\circ(-cx_i)
    \psi_F\!\left(\tr_F
         (\gamma_j D_x M_j(x_j)/(1+M_j(x_j)))\right).}
\end{equation*}
Indeed \(1+D_x(1+M_j(x_j))^{-1}\) is ordinary. The linear
term in the quotient is
\(\tr_F((\gamma_i-\gamma_j)M_i(x_i))=-\varpi^{1-a}B(Qx_i)\),
where \(B(t_0+t_1z_i)=t_1\), since
\(Z_j-Z_i=\varpi Q(Z_i)e_{12}\). This gives the display
by \(\psi_{E_i}^\circ(t)=\psi_F(B(z_i t))\). The calculation
only needs \(v+v_{E_i}(x_i)\ge a\). On grades \(>S/2\) the
last correction is trivial, of grade at least
\(2v_{E_i}(x_i)-S>0\), so \(-c\) is ordinary for \(\theta\).

We determine the sign directly from the two quadratic row integrals.
Write \(X=z_i,\ Z=z_j\), with monics \(W^2+p_XW+n_X\)
and \(W^2+p_ZW+n_Z\), and put
\[
 l=p_Z-p_X,\quad M=n_Z-n_X,\quad e=M+lX=-\varpi Q(X),
 \quad e'=M+lZ,\quad \phi(t)=\psi_F(\varpi^{-a}t).
\]
Thus \(g_j(\gamma_i)=\varpi^{-2a}e\),
\(g_i(\gamma_j)=-\varpi^{-2a}e'\), and the trace phase in
\eqref{eq:calculation-89} is \(\phi(2l)\).
Write \(P_X,P_Z\) for the two multiplication maps and
\(G_Z=P_Z(Z)\). We claim that the remaining factor is
\[
 \mathcal I_{ij}=q_F^{-v/2}
       \sum_{u\in U_{E_i}^{a-v}/U_{E_i}^a}
       \theta(u)^{-1}\psi_{E_i}^\circ(-c(u-1)),
 \qquad U_{E_i}^0=\OO_{E_i}^\times ,
\]
where \(q_F\) is the residue cardinality.

For \(v<a\), apply Lemma~\ref{calcs:A2.2} with
\(x=\gamma_i,\ y=-\gamma_j,\ \Lambda_y=\Lambda_j^{-1}\)
and \(d=v+2\). The two norm arguments are precisely the monic
values above. For \(u=u_0+u_1X\) put \(s(u)=u_0+u_1(Z+l)\).
In the companion bases
\[
 D=P_X(u)-P_Z(s(u))=u_1\begin{pmatrix}-l&M\\0&0\end{pmatrix}
 \in\frP^a ,
\]
since its grade is at least \(2\lfloor(a-v)/2\rfloor+d-1\).
In evaluating \(\Lambda_j(P_X(u))/\Lambda_j(s(u))\), replace
\(P_Z(s(u))^{-1}\) in the ordinary trace by \(P_X(u)^{-1}\).
The error after multiplication by \(G_ZD\) lies in
\(\frP^{2a+1}\), with trace in \(\pp_F^{a+1}\). Now
\[
 \tr_F(G_Z D P_X(u)^{-1})
   =u_1\,\frac{Mu_0-lu_1n_X}{N_{E_i/F}u}
   =u_1 B(X\bar e/u).
\]
Consequently the second term of the row phase converts
\(\Lambda_j(s(u))\) into \(\Lambda_j(P_X(u))\) with positive sign.
The first term gives
\(\phi(B(e(u-1)))=\psi_{E_i}^\circ(-c(u-1))\).
This proves the sum before averaging, also after any change of the
first field label trivial on \(U_{E_i}^a\), without a stationarity
assumption on the changed label.

For \(v=a\), the distance is \(a+2\) and \(\theta\) has height
\(S=a-1>0\) by the ordinary formula. Lemma~\ref{calcs:A2.3}
uses the additive character \(\psi_{E_i}^\circ(\,\cdot\,/\gamma_i)\).
Its centred answer is
\(\omega_j(-1)\theta(\gamma_i)^{-1}w_{E_i}(\theta,\psi_{E_i}^\circ)\),
where \(\omega_j=\Lambda_j|_{F^\times}\).
The Tate sum at \(-c\), of valuation \(-S\), gives the claimed
unit sum times \(\theta(-c)^{-1}\psi_{E_i}^\circ(-c)\).
Here \(-c\gamma_i=\varpi^{-2a}e\) and
\(P_X(e)=P_Z(e')(1+l e_{12})\), with the last factor in
\(1+\frP^a\) of ordinary value \(\phi(l)\). Hence
\[
 \theta(-c\gamma_i)^{-1}
   =\Lambda_i(g_j(\gamma_i))^{-1}\Lambda_j(g_i(\gamma_j))
       \omega_j(-1)\phi(l).
\]
The two central signs cancel and
\(\psi_{E_i}^\circ(-c)=\phi(l)\), giving \(\phi(2l)\) again.
The two exponents are respectively \(4a-(v+2)\) and
\(2a-2+a\), both \(m+S\) in their ranges.

Finally put \(k=\lfloor S/2\rfloor+1\). Translation by
\(z\in U_{E_i}^k\) multiplies a summand by
\(\psi_{E_i}^\circ(-c(u-1)(z-1))\).
Averaging keeps exactly \(v_{E_i}(u-1)\ge S+1-k=\lceil S/2\rceil\),
with weight \(q_F^{a-k-v/2}\) per surviving coset modulo \(U_{E_i}^k\).
For odd \(S\) only the identity coset remains, of weight one.
For \(S=2r\) each weight is \(q_F^{-1/2}\).
Substitution of the displayed formula for \(\theta\) cancels the
linear phase. Removing its matrix denominator costs grade at least
\(3r-S=r>0\), giving exactly \eqref{eq:calculation-90}.
The polar on grade \(r\) is
\(\psi_{E_i}^\circ(-c x_i x_i')\), a perfect pairing since
\(v_{E_i}(c)=-2r\).

\proofstep{4}{Close deformations of the test}\hypertarget{proofstep:5508630}{}  Take any actual test \(T_w\) of Lemma~\ref{calc:255uu} with \(h(w)<D\) by an increasing margin, bounding the whole inducing change in this way. It admits a representative \(f_w=f-\varpi Q_w\) with \(v_E Q_w\ge\nu+2\) and \(\mathcal{Q}_w=\mathcal{Q}_0\) from grade \(r\). Indeed its distance from the mark in the conductor \(m+\text{distance}\) is bounded by \(\max(L,2h(w)-L)\) by Mackey. For distinct ordinary classes the quadratic row of
Lemma~\ref{calcs:A2.2} at distance \(v+2\) gives Swan
\(4a-v-2=m+(m-v)\), independently of the quartic.
Thus \(m-v<2r\) gives \(v\ge\nu+2\). In the common
group start with the original polynomial. For \(u>m\) we have \(2r=(u-1)/2\ge a\),
\(\nu+2\le a\) and \(2r+\nu+2=m+1\), precisely the
conditions for the last-column calculation of
\eqref{eq:calculation-196}. When \(u=m\), start in the common group with change of height \(<2r\) by an increasing margin. The normalized quotient is already additive on increments from grade \(r\) since \(2r\) is above the height of this change. Thus the same additive adjustment works even though \(2r=a-1\); the required companion change has order \(\ge m-\text{height}>\nu+1\). This also shows that the representatives can be chosen regularly in this boundary case.

In comparing each \(T_i\) with \(T_w\) or the original mark, the angular factors in \eqref{eq:calculation-89} are identical. For the second, even, distance use \eqref{eq:calculation-90}: the normalized values agree at \(r\), and the leading matrix displacement in the last term is unchanged. Hence the ratio of the products of the two rank-two pairs is exactly the ratio at \(w,0\) of
\begin{equation}\label{eq:calculation-91}
\fitmath{.86\linewidth}{\psi_F\big(2\tr\beta-4\Tr\gamma_w\big)
       \lambda_*(g_w(\beta))^{-1}\chi_w(f_\beta(\gamma_w)),}
\end{equation}
where \(\beta=\varpi^{-a}b\) in the moving quartic algebra, \(\lambda_*\) is the product of the two labels, and \(f_\beta\) the monic of this coefficient. This follows by multiplying \eqref{eq:calculation-89}. At the nonsplit polynomial the test displacement has
order at least \(\nu+2\), and the normalized agreement
holds in particular from \(r+1=\lceil j/2\rceil\),
where \(j=(u+1)/2\). Thus the transport calculation
following \eqref{eq:calculation-313} keeps the recursive group,
its character and the same extended type. Only that
calculation is needed here. Formula \eqref{calc:262a}
therefore gives the same expression with the full compact
label. Indeed the trace prefactor is \(2\varpi^{1-a}\)
times the linear coefficient of the corresponding \({\sf B}\).

This specializes the formula for the ratios, including the
angular factors. For use with varying labels, suppose a
product of such ratios, possibly with an additional field
evaluation, is independent of the two free extensions.
Its total field argument then lies in \(U^{r+1}\) on
each split factor by character separation. Writing it
as \(1+x_0(b)+x_1(b)b_y\), the orders of \(x_0\)
on the two factors coincide whereas those of \(x_1b_y\)
differ by one when \(x_1\ne0\). The smaller order
\( \min(v_E x_0,v_E x_1+\nu) \) is therefore attained
on at least one factor. This is exactly the domain of
\eqref{eq:calculation-88} for the product. An individual
ratio need not lie in this domain.
\end{proof}

\chapter{Split marks below the middle depth}\label{ch:lower-split}

We first treat split restriction below the middle depth. For an
induced minimizing test of least break $i$, write $L=m-2i$ and
$2m+u$ for the minimum pair Swan conductor. In the present range
$u<m$ and $u<2L$. We recover the character at the fixed minimum
by varying the quadratic test. We then compare the signs as the
central character varies and pass to the inducing endpoints.

\section{Standard factors and shallow minimizing tests}\label{app:E3}\runningguide{Part \thepart\quad\S\thesection\qquad Standard factors and shallow minimizing tests}

Restriction to the quadratic field singles out the summand of
Swan conductor $u$. The scalar and marked comparisons first
determine the full lower label. Varying the minimizing test then
gives the remaining pair factors.

\subsection{Standard factors and the minimizing integral}

\begin{proposition}[Signed standard comparison in the shallow range]\label{calcs:E3.1}
Take the compact data \eqref{calc:254a}--\eqref{calc:258a} and assume
\begin{equation}\label{calc:259a}
\fitmath{.86\linewidth}{2u<m .}
\end{equation}
Let \(T\) correspond to \(\tau_0\) over \(F\) and \(R_E\)
to \(\rho\) over \(E\), using the local rank-two theorem.
The construction on marked presentations works in both
directions. For every scalar character \(\mu\) and every
corresponding rank-two pair \(T',\tau'\), it gives
\begin{equation}\label{calc:259b}
\fitmath{.86\linewidth}{\begin{gathered}
    \det Y=\omega_\Pi,\qquad
    \epsilon(Y\mu,\psi_F)=\epsilon(\Pi\mu,\psi_F),\\
    S(Y,T')=S(\Pi,\tau').
 \end{gathered}}
\end{equation}
The marked quadratic approximant and the choices of ordinary
presentations remain fixed. The absolute rank-two phase is
still to be determined.
\end{proposition}
\begin{proof}
For induced \(T\), choose a quadratic inducing field
\(P/F\) of least break \(i\), so \(3i\le m\).
For primitive \(T\) put \(i=m/3\), the projective break.
The compact field \(E\) has break \(l\ge i\) by the
rank-two argument of \eqref{calc:140b}. To recall the bounds,
\(\Sw\det T\le(m-i)/2\) by restricting
the inducing character to \(F^\times\) and including
the discriminant character, or by the primitive
bound there. The trace of \(\gamma\) on the ordinary
ground grades starting at \(b=\lceil(m+1)/4\rceil\)
therefore gives
\begin{equation*}
\fitmath{.987\linewidth}{l=\min(2e,m+2v_F\Tr_{E/F}\gamma)
    \ge\min(2e,i,m+2-2b)=i .}
\end{equation*}
The first equality follows by scaling \(\gamma\)
to the uniformizer \(z\) and evaluating the derivative
of its polynomial. Here \(i\le2e\) also for primitive
\(T\), by the tame cubic calculation.

\proofstep{1}{The tensor construction when \(u<2i\)}\hypertarget{proofstep:5513190}{} Suppose that \(u<2i\). 

As \(u/2<l\), \(R_E\) extends uniquely to a rank-two
\(R\) over \(F\) trivial on \(W_F^{u/2+}\).
Indeed \(W_E W_F^{u/2+}=W_F\) and the intersection
with \(W_E\) is \(W_E^{u/2+}\). The same assertion
on wild inertia shows that restriction and this
extension preserve wild irreducibility. The Swan of
\(R\) is \(u\). Set
\begin{equation}\label{calc:259c}
\fitmath{.86\linewidth}{Y=T\otimes R .}
\end{equation}
The restriction of \(T\) to \(H=W_F^{u/2+}\) is
irreducible. In the induced case \(H\) still interchanges
the two inducing lines, which remain distinct on
\(H\cap W_P\) because their character ratio has height
\(m-2i\ge i\). In the primitive case \(H\) still
maps onto the whole projective wild four-group by its
sole break. Thus the multiplicity space of \(T|_H\)
in \(Y\) is \(R\), giving wild irreducibility of \(Y\).
Its slope is \(m/2\). On \(W_F^{u/2}\) the multiplicity
space has no invariants, so \eqref{calc:252b}, or direct integration,
gives \(S(Y,T)=2m+u\). Conversely for any \(Y\) in \eqref{calc:253a}
one has \(r\le u/2\) by \eqref{calc:252b}. Hence \(T|_{W_F^{r+}}\)
is irreducible, \(r=u/2\), and the Hom construction in
\eqref{calc:252a} recovers exactly \(R\).

For \(A=T\mu\) its slope is \(\max(m/2,h)\).
\cite[4.6]{DeligneHenniart} applied to \(R-1-\det R\) is
strict since \(u/2<m/4\). It gives
\(w(Y\mu)=w(T\mu)\,w(T\mu\det R).\)
Write \(\alpha=\det R\); it has height at most
\(\lfloor u/2\rfloor<m/4\). In the rank-two calculation
at \(\gamma+C\) its determinant twist is trivial on the
variable groups of the test and its Fourier transform.
Indeed all groups have grade at least \(a=(m+1)/2\)
and determinant increments of order at least
\(\lceil a/2\rceil\). The ratio is therefore
\(\alpha(N_{E/F}(\gamma+C))^{-1}\), exactly
\(\omega_\rho(\gamma+C)^{-1}\) by restriction.
The determinant of the tensor is
\((\det T)^2\alpha^2\), also as in \eqref{calc:258a}.
This proves \eqref{calc:259b} in the tensor case.

\proofstep{2}{Quadratic induction when \(2i<u\)}\hypertarget{proofstep:5515182}{} Suppose that \(2i<u\). 

Here \(T=\Ind_{P/F}\chi\) and
\(m>2u>4i\). Identify \(E\) with \(P\) so the
compact \(\gamma\) and the raw ordinary coefficient
\(c\) of \(\chi\) satisfy
\begin{equation}\label{calc:259d}
\fitmath{.86\linewidth}{v_P(\gamma/c-1)\ge a-i .}
\end{equation}
Here is a direct proof of the common coefficient used also in \eqref{calc:18} and \eqref{calc:134b}. It uses only \(m=2a-1\ge4i+1\) and the signed quadratic standard and central-character comparisons. Put \(c_0=\lfloor m/4\rfloor\), so \(c_0\ge i\), \(\lceil a/2\rceil=c_0+1\). For a ground character \(\mu\) of height at most \(c_0\) the compact standard ratio is \(\mu(N\gamma)^{-1}\), since its determinant twist leaves the entire ordinary matrix law unchanged. In the arithmetic Tate sum the residual grade is \(b=\lceil(m-i)/2\rceil\). One has \(b>c_0\) and \(\lfloor(b+i+1)/2\rfloor>c_0\). Thus the norm pullback is trivial on the whole residual group, including a possible middle digit, and the ratio is \(\mu(Nc)^{-1}\). The induction constant cancels. By character separation \(N\gamma/Nc\in U_F^{c_0+1}\). Comparing the two central characters on \(U_F^{c_0+1}\), where the quadratic determinant character is trivial and both labels are ordinary, gives
\(v_F(\Tr\gamma-\Tr c)\ge-c_0 .\)
These estimates hold with each coefficient in its own field. In the companion bases for \(\varpi^a\gamma,\varpi^a c\), the matrix difference has order at least
\(\min(2(a-c_0),\,2(c_0+2)-1)\ge a+1\).
Indeed the off-diagonal entry is the difference of the two signed constant coefficients and costs one chain grade. Write \(Z,Z'\) for these two uniformizer matrices.
For any nonzero \(x+yZ\) with \(x,y\in F\), its shift is
\(\min(2v_F x,1+2v_F y)\) by parity. The difference
\(y(Z'-Z)\) has shift at least \(2v_F y+a+1\).
Thus the two multipliers agree modulo \(1+\frP_2^a\)
in relative terms, for every valuation. The extended groups
coincide. Dividing \(Z'-Z\) by \(\varpi^a\) gives grade at
least \(1-a\), so trace duality gives the same character
on \(1+\frP_2^a\). Restrict the given extended character
to the new field.

The traces and determinants therefore
agree to weights \(a+1,a+2\) respectively, in quadratic
valuation, by their entry ideals. Thus the polynomial
of \(z\) evaluated at \(\varpi^a c\) has order at least
\(a+2>2(i+1)\). The derivative still has order \(i+1\).
Hensel's lemma gives \eqref{calc:259d}. If the common coefficient
was specified only on \(U_P^a\), changing to the true
arithmetic midpoint changes it by order at least
\(1-i-a\) by raw trace duality. The relative gain
\(m+1-i-a=a-i\) preserves \eqref{calc:259d}.

Now put \(R=R_E\) over \(P\) and take the induction of \eqref{calc:253b}.
\begin{equation}\label{calc:259e}
\fitmath{.86\linewidth}{Y=\Ind_{P/F}(\chi R).}
\end{equation}
Indeed \(u<2(m-2i)\). The determinant is
\((\det T)^2(\det R)|_{F^\times}\) by the induction
determinant formula. For \(\eta=\chi\mu_P\) write
\(H=\max(m,2h)-i\). Its height is \(H\), since for
\(h>i\) the height of \(\mu_P\) is \(2h-i\), and
for \(h\le i\) it is at most \(i\). Put
\(d=\Sw_P\det R\le\lfloor u/2\rfloor\).
We have \(u<H,\ H-d>h,\ H-d>H/2\), and
\(a-i>d\). On \(U_P^{H-d}\) the character \(\eta\)
has ordinary coefficient \(c+C\). In fact the norm
term of order at least \(H-d\) is killed by \(\mu\)
and the trace has order at least
\(\lfloor(H-d+i+1)/2\rfloor>h/2\).
The linear law of \(\chi\) holds there as well.
\cite[4.6]{DeligneHenniart} for \(R-1-\det R\) against
\(\eta\), followed by rank-one variation, gives
\begin{equation*}
\fitmath{.987\linewidth}{w_P(\eta R,\psi_P)/w_P(\eta,\psi_P)^2
                           =(\det R)(c+C)^{-1}.}
\end{equation*}
The rank-one variation follows directly by restricting
the Tate integral to \(U_P^{H-d}\) translates, fixing
its multiplicative argument modulo \(U_P^{d+1}\).
By \eqref{calc:259d} the answer is unchanged on replacing \(c\)
by \(\gamma\), since \(m\) is odd and \(2h\) even.
The induction constants cancel between \(Y\mu\) and
two copies of \(T\mu\). This proves the standard
comparison by \eqref{calc:258a}. In both constructions \eqref{calc:249b}
supplies every rank-two conductor and the standard
Swans already agree.

Conversely, with a marked \(T\) and an ordinary compact
presentation of its correspondent, take the recovered
\(R\) in the tensor case and restrict to \(E\), or take
the recovered \(R\) of \eqref{calc:253b} in the induction case
using \eqref{calc:259d}. In each case choose any ordinary
presentation of its rank-two correspondent over \(E\)
at \(\psi_E^\circ\). We use \eqref{calc:254a} to construct the
quartic coefficient, \eqref{calc:255c} to prescribe the field
character, and \eqref{calc:257a} to choose the extension of the
type. This inverts the construction on the given
presentations and proves existence in both directions
for \eqref{calc:259b}. In particular no matching of shallow
quadratic fields by a change of characteristic
is required.
\end{proof}

\begin{proposition}[Induced comparison and the minimizing phase]\label{calcs:E3.2}
Let \(T=\Ind_{P/F}\chi\) have inducing break \(i\).
Write \(L_0=m-2i\) and assume
\begin{equation}\label{calc:260a}
\fitmath{.86\linewidth}{m>4i,\qquad u\le L_0 .}
\end{equation}
The marked induced construction \eqref{calc:259e} satisfies all the determinant, scalar-factor and rank-two conductor comparisons in \eqref{calc:259b}. If \(u<m-2i\), its phase at the marked minimizing test is
\begin{equation}\label{calc:260b}
\fitmath{.86\linewidth}{{w_F(Y\otimes T^\vee,\psi_F)=
      \omega_\rho(\gamma)^{-1} w_E(\rho,\psi_E^\circ).
 }}
\end{equation}
At \(u=m-2i\), the factorization \eqref{calc:253d} retains the rank-two twist.
\end{proposition}
\begin{proof}
We reserve \(L\) for the field of \eqref{calc:254a}.
We use \eqref{calc:259e} throughout, including \(u<2i\).
Indeed \(u<m,\ u<2L_0\), so \eqref{calc:258a} and \eqref{calc:253b} apply.
In \eqref{calc:259d} we have
\(a-i=(L_0+1)/2>\lfloor u/2\rfloor\). For the scalar
calculation there, \(H\ge m-i>u\) and
\begin{equation*}
\fitmath{.987\linewidth}{H-d-h=\max(m-h,h)-i-d
                     \ge (m+1)/2-i-(L_0-1)/2=1 .}
\end{equation*}
Thus all estimates used there persist, including at
\(u=L_0\). When \(u<2i\) this induction equals \eqref{calc:259c}
by projection and the unique shallow extension of \(R_E\).

To prove \eqref{calc:260b} for \(u<L_0\), set \(\eta=\chi^\sigma/\chi\), of height
\(L_0\). At \(d=\Sw_P\det R\) its linear
coefficient on \(U_P^{L_0-d}\) is \(c^\sigma-c\).
Indeed for \(v_P x\ge L_0-d\) use
\begin{equation*}
\fitmath{.987\linewidth}{\frac{1+x^\sigma}{1+x}
        =1+\frac{x^\sigma-x}{1+x},\qquad
 v_P(x^\sigma-x)\ge v_Px+i .}
\end{equation*}
The increment is ordinary for \(\chi\) since
\(L_0-d+i>(m-i)/2\), and the denominator correction
is invisible since \(2(L_0-d)+i>m-i\).
Invariance of \(\psi_P\) under \(\sigma\) gives the
stated coefficient. Here \(c\) is chosen on the true
arithmetic midpoint as in \eqref{calc:259d}.

\cite[4.6]{DeligneHenniart} and the same Tate variation,
now using \(u<L_0\), give
\begin{equation*}
\fitmath{.987\linewidth}{w_P(R^\sigma\eta,\psi_P)
       =w_P(\eta,\psi_P)^2\,(\det R)(c-c^\sigma)^{-1}.}
\end{equation*}
The square is one, since \(\eta^\sigma=\eta^{-1}\)
and \(\eta(-1)=1\). Moreover \eqref{calc:259d} implies
\begin{equation*}
\fitmath{.987\linewidth}{\frac{\gamma-\gamma^\sigma}{c-c^\sigma}
                              \in U_P^{a-i}.}
\end{equation*}
Indeed the numerator of the difference gains \(i\)
on applying \(1-\sigma\), and \(c-c^\sigma\) has
order exactly \(-m+i\), by scaling to a uniformizer.
Thus the determinant takes the same value at both
differences. Finally
\(f'(z)/z=(\gamma-\gamma^\sigma)/\gamma\).
Changing the additive character in the first factor
of \eqref{calc:253d} from \(\psi_P\) to \(\psi_E^\circ\) now
gives \eqref{calc:260b}, with its sign. At \(u=L_0\) the strict
stability step is unavailable, and \eqref{calc:253d} retains
the true rank-two twist instead.
\end{proof}

\begin{lemma}[Polynomial endpoints of the minimizing integral]\label{calcs:E3.3}
Keep the marked compact data \eqref{calc:254a}--\eqref{calc:258a}, with \(u<m\), and let \(g_\gamma,f_\beta\) be the monic characteristic polynomials of \(\gamma,\beta\). With the dual test convention,
\begin{equation}\label{calc:261a}
\fitmath{.86\linewidth}{{\lambda_D(g_\gamma(\beta))^{-1}\chi_E(f_\beta(\gamma))
    = \omega_\rho(\gamma)^{-1}w_E(\rho,\psi_E^\circ)
                 \psi_E^\circ(-2\Tr_{L/E}G).
 }}
\end{equation}
The final additive factor is one if \(u<4e\). This is an identity of field evaluations; it does not identify the left side with the compact Rankin--Selberg integral.
\end{lemma}
\begin{proof}
Write \(\mathcal D=\lambda_D(g_\gamma(\beta))^{-1}\chi_E(f_\beta(\gamma))\).

Indeed, by \eqref{calc:254a},
\begin{equation*}
\fitmath{.987\linewidth}{g_\gamma(\beta)=\varpi^{-m}y,\qquad
   f_\beta(\gamma)=-\varpi^{-2m}A(z)
                              =N_{L/E}(\varpi^{-m}Y).}
\end{equation*}
In \eqref{calc:255c} the two approximant labels cancel, and
\(\varpi^{-m}Y=\gamma G\). It remains to compute
\(c(Y)\). Write \(A(X)=A_0+A_1X,\ B(X)=B_0+B_1X\).
In the two blocks \(1,Y\) over \(E\), the discrepancy
\(\widetilde M_Y-M_Y\) vanishes except on \(zY\),
where it has value \(\varpi(A_1Y+B_1Y^2)\) under
the identification. Since
\begin{equation*}
\fitmath{.987\linewidth}{M_Y^{-1}=
    \begin{pmatrix}-B(z)/A(z)&1\\1/A(z)&0\end{pmatrix},}
\end{equation*}
the only diagonal block of \(Q_Y-1\) that can contribute
to the \(\gamma\)-trace is
\(\varpi B_1 M_{A(z)} e_{12} M_{1/A(z)}\).
Replacing \(\beta\) by \(\gamma\) in that trace costs
order at least \(\delta-u>0\). Cyclicity and \eqref{calc:254b}
therefore give
\begin{equation*}
\fitmath{.987\linewidth}{c(Y)=\psi_F(\varpi^{1-a}B_1)
            =\psi_E^\circ(\Tr_{L/E}G).}
\end{equation*}
The ordinary rank-two factor of \(\rho\) is
\(\xi_0(G)^{-1}\psi_E^\circ(\Tr_{L/E}G)\).
This proves \eqref{calc:261a}, including the sign of the trace.

For \(u<4e\) the last factor of \eqref{calc:261a} is one, since
\begin{equation*}
\fitmath{.987\linewidth}{v_F(\varpi^{1-a}B_1)\ge
                 1-a+\lceil(\delta-1)/4\rceil
                      =\lceil(1-u)/4\rceil .}
\end{equation*}
For larger \(u\) the formula retains it. In particular
in \eqref{calc:260b} the desired exact compact evaluation in these
coordinates is
\begin{equation}\label{calc:261b}
\fitmath{.86\linewidth}{{\qquad
       w(\Pi\times\tau_0^\vee,\psi_F)
               \ \stackrel{?}{=}\ 
          \mathcal D\,\psi_F(2\varpi^{1-a}B_1).
               \qquad}}
\end{equation}
We must still evaluate the integral, with the
generic signs of the companion matrices and the odd
operator of \eqref{calc:257a}. An identity for the two polynomial
arguments alone cannot justify dropping the displayed
additive factor.
\end{proof}

\subsection{Variation of the test and the correction at the endpoint}

\begin{proposition}[Variation of the minimizing test]\label{calcs:E3.4}
Assume \(u<m\) and keep the marked \(E,\gamma,\chi_E,\rho\)
of \eqref{calc:258a}. Let \(\alpha\) be any character of \(E^\times\)
of height at most \((u-1)/2\), and write \(\tau_\alpha\)
for the quadratic type with the same coefficient \(\gamma\)
and label \(\chi_E\alpha\). Then
\begin{equation}\label{calc:263a}
\fitmath{.86\linewidth}{{\begin{aligned}
   \{\tau:S(\Pi,\tau)=2m+u\}
       &=\{\tau_\alpha:\Sw_E\alpha\le(u-1)/2\},\\
   w(\Pi\times\tau_\alpha^\vee,\psi_F)
       &=\omega_{\rho\alpha^{-1}}(\gamma)^{-1}
                 w_E(\rho\alpha^{-1},\psi_E^\circ).
 \end{aligned}}}
\end{equation}
On \(\rho\) the twist is via the determinant over \(E\).
Thus the compact roots at all the minimizing tests
are given by one lower-rank scalar family.
\end{proposition}
\begin{proof}
The approximating character used in \eqref{calc:255a} gives
the detector \(\tau_0\) in \eqref{calc:248a}. Indeed on
\(H^{u+1}\) the correction of coefficient \(\beta-\gamma\)
is trivial by its grade \(-u\). A minimizing test must have
depth \(m/2\), since unequal depths give Swan at least \(4m\).
Writing \(x\) for its distance from \(\tau_0\), the quadratic
pair has Swan \(m+2x\), so the criterion is
\(2x\le (u-1)/2=j-1\) by integrality.

Use just the compact calculation in the proof of
Lemma~\ref{calcs:E1.11}. If the trace and norm precision
\(D\) there is below \(a\), then \(2x=m-D\ge a>j-1\).
Otherwise one may take the common coefficient \(\gamma\).
Indeed in the two power bases the uniformizer matrices
differ by grade at least \(a+1\), so every field multiplier
agrees with its counterpart to relative grade at least \(a\).
This identifies the extended groups and the character on
\(1+\frP_2^a\). On restricting the test label to \(E^\times\)
write it as \(\chi_E\alpha\). Now \(2x=\Sw_E\alpha\),
including zero for a tame or unramified quotient.
Thus exactly the changes trivial on \(U_E^j\) occur.

\proofstep{1}{The action of the auxiliary field}\hypertarget{proofstep:5529424}{} 

The point is that \(\delta>m\), so \(Q_x\in1+\frP^{m+1}\)
for every \(x\in L^\times\). Consequently in the
fixed filtered realization
\begin{equation}\label{calc:263b}
\fitmath{.86\linewidth}{\begin{aligned}
   J&=M_{L^\times}(1+\frP_B^j)(1+\frP^m),\\
   H^1&=M_{U_L^1}(1+\frP_B^j)(1+\frP^{m+1}).
 \end{aligned}}
\end{equation}
Here the notation \(M\) refers to the true \(E\)-linear
multiplication. On \(1+\frP^{m+1}\) the law is
ordinary for \(\gamma\), since \(\beta-\gamma\) has
order \(-u>-m\). On \(1+\frP_B^j\) the action
is scalar, with character
\begin{equation*}
\fitmath{.987\linewidth}{(\chi_E\circ\det_E)(1+X)\,
                 \psi_E^\circ(\tr_E(M_G X)).}
\end{equation*}
This is \eqref{calc:254b}. On \(M_{L^\times}\) the even action
and the odd overlap defined by \eqref{calc:257a} give exactly
\begin{equation}\label{calc:263c}
\fitmath{.86\linewidth}{(\chi_E\circ N_{L/E})\,\xi_0 .}
\end{equation}
In fact the difference from the action of \(\ell x\)
is the scalar \(c(x)\) in \eqref{calc:255c}. The upper weight
is defined using the leading grades and the ordinary
trace with \(\gamma\) on grade \(m\), unchanged since
\(m-u>0\).

These data determine the extended type on \(J\).
Indeed the character on \(H^1\) fixes the Heisenberg
representation of \(J^1\). Extensions differ by
characters of \(J/J^1\), which is already covered by
\(M_{L^\times}\). The even scalars and nonzero odd
overlap fix that character uniquely. This argument
also applies if one changes the odd relative coefficient
to another one in \(L\) and reconstructs the quartic.
Both filtered identifications use \(L\) itself, with
its \(E\)-chain and intrinsic parity. The ordinary
matrix law, the action on \(1+\frP_B^j\)
and \eqref{calc:263c} suffice to compare the resulting types.

\proofstep{2}{Simultaneous change of the two labels}\hypertarget{proofstep:5531325}{} 

Take an ordinary coefficient \(d_\alpha\) for \(\alpha\)
at \(\psi_E^\circ\), zero at height zero. Replace
\begin{equation*}
\fitmath{.987\linewidth}{\chi_E\longmapsto\chi_E\alpha,\qquad
       G\longmapsto G-d_\alpha,\qquad
       \xi_0\longmapsto \xi_0(\alpha^{-1}\circ N_{L/E}).}
\end{equation*}
The coefficient remains of odd order \(-u\) in \(L\)
because \(2\Sw_E\alpha<u\).
On \(1+\frP_B^j\) the determinant twist is
exactly the linear trace with \(d_\alpha\). Indeed
the trace has order at least \(\lceil j/2\rceil\),
above half the height, and the determinant of the
increment has order at least \(j\), above the height.
Thus the marked relative data are those of
\(\rho\alpha^{-1}\) and the two changes in the
displayed scalar action cancel. The new approximant
is ordinary at \(\gamma\) since \(j\le a\).
The product \eqref{calc:263c} is unchanged as well. Applying
\eqref{calc:254a}--\eqref{calc:257a} to the changed data therefore gives the
same compact quartic. Now \eqref{calc:262a} and \eqref{calc:261a}
on that new presentation prove \eqref{calc:263a}.
\end{proof}

\begin{proposition}[Signed minimizing tests in the induced range]\label{calcs:E3.5}
Suppose
\begin{equation*}
\fitmath{.987\linewidth}{T=\Ind_{P/F}\chi,\qquad
                     m>4i,\qquad u<m-2i .}
\end{equation*}
Keep the construction of \eqref{calc:260a}, including the
identification \eqref{calc:259d}. Then for every minimizing
rank-two test \(T'\) and its local correspondent
\(\tau'\) one has
\begin{equation}\label{calc:264a}
\fitmath{.86\linewidth}{{\gamma(Y\otimes(T')^\vee,\psi_F)
                      =\gamma(\Pi\times(\tau')^\vee,\psi_F).
  }}
\end{equation}
Equivalently these are all rank-two tests of odd
pair Swan. The standard identities and determinant
are already \eqref{calc:259b}.
\end{proposition}
\begin{proof}
To see this take \(\alpha\) as in \eqref{calc:263a} and view it
also on \(P\). The parameter of \(\tau_\alpha\) is
\begin{equation}\label{calc:264b}
\fitmath{.86\linewidth}{T_\alpha=\Ind_{P/F}(\chi\alpha).}
\end{equation}
Indeed its determinant agrees by restriction of the
new label. In the compact calculation with any scalar
\(\mu\) the ratio to \(\tau_0\) is
\(\alpha(\gamma+C)^{-1}\). On the arithmetic side
the ratio is \(\alpha(c+C)^{-1}\), by the Tate
variation of \eqref{calc:259e}, now with
\(d=\Sw_P\alpha\le(u-1)/2\).
All its bounds were proved with this upper bound
on \(d\) in \eqref{calc:260a}. The two values agree by \eqref{calc:259d}.
Conductors are unchanged and rank-two local converse
proves \eqref{calc:264b}.

On replacing \(\chi\) by \(\chi\alpha\) and \(R\)
by \(R\alpha^{-1}\), the induced quartic in \eqref{calc:259e}
is unchanged. The coefficient \(c\) remains ordinary
at the true arithmetic midpoint, since
\(\Sw_P\alpha<(m-i)/2\).
The coefficient change over \(E\) is exactly that
of \eqref{calc:263a}, by rank-two twist compatibility. Formula
\eqref{calc:260b} on the changed presentation is therefore
precisely \eqref{calc:263a}. The two minimum loci coincide by
\eqref{calc:249b}, proving \eqref{calc:264a}.

This proves independence under simultaneous changes
of the marked minimizing test in this fixed realization.
It also fixes the sign of the unramified quadratic
twist there. Here the pair Swan is odd and the embedded coefficient
is fixed up to the indicated label changes. For the comparison
as the test varies see Theorem~\ref{thm:signs}.
\end{proof}

\begin{proposition}[The correction at the inducing endpoint]\label{calcs:E3.6}
Assume \(m>4i\) and \(u=m-2i\), with \(E=P\) as in \eqref{calc:260a}. The marked induced construction admits the unramified sign correction \eqref{calc:265a}, for which both \eqref{calc:259b} and \eqref{calc:264a} hold. The correction is involutive on the marked presentations and therefore gives the same two-sided inverse. If the residue field has order two, the correcting unramified character takes value \(-1\) at a uniformizer.
\end{proposition}
\begin{proof}
Keep \(m>4i\) in \eqref{calc:260a} and take \(u=m-2i\).
Identify \(E=P\) as there. Set
\begin{equation*}
\fitmath{.987\linewidth}{s_0=z/f'(z),\qquad \eta_0=\chi/\chi^\sigma,\qquad
   U=(c-c^\sigma)/s_0,\qquad
   \varepsilon_*=\psi_E^\circ(-N_{L/E}G/U).}
\end{equation*}
Then \(v_E U=-u\) and the argument of \(\psi_E^\circ\)
is a unit. In particular \(\varepsilon_*\in\{1,-1\}\).
Let \(\nu_*\) be unramified on \(F\) with
\(\nu_*(\varpi)=\varepsilon_*\). The corrected construction is
\begin{equation}\label{calc:265a}
\fitmath{.86\linewidth}{{\qquad
      Y_*=\nu_*\otimes\Ind_{P/F}(\chi R).
      \qquad}}
\end{equation}
For this construction both \eqref{calc:259b} and \eqref{calc:264a} hold at
equality, with the same inverse after applying this
involutive correction. Over the binary residue field
the sign is always negative, because the argument is
a unit and the residue additive character is nontrivial.

Indeed conjugate the second factor in \eqref{calc:253d}, obtaining
\(w_E(R\eta_0,\psi_P)\). As in the calculation of \eqref{calc:260b},
but using \(v_Px\ge (u+1)/2\), the character \(\eta_0\)
is ordinary there with coefficient \(c-c^\sigma\) for
\(\psi_P\), hence \(U\) for \(\psi_E^\circ\).
Indeed \(2v_Px+i>m-i\) and \(v_Px+i>(m-i)/2\).
Also \(w_E(\eta_0,\psi_P)^2=1\).

We apply the rank-two upper scalar calculation of \eqref{calc:258a}
over \(E\) to \(\rho\) and the height-\(u\) character
\(\eta_0\), with \(x=G/U\) of \(L\)-order \(u\).
Changing both numerator and denominator to the normalized
character gives
\begin{equation}\label{calc:265b}
\fitmath{.86\linewidth}{\begin{aligned}
  \frac{w_E(R\eta_0,\psi_P)}{w_E(\eta_0,\psi_P)^2}
     &=(\det R)(s_0 U)^{-1}
        \psi_E^\circ(\Tr_{L/E}G)\,
           \xi_0(1+x)^{-1}\eta_0(N_{L/E}(1+x))^{-1}\\
     &=(\det R)(c-c^\sigma)^{-1}\,\varepsilon_* .
 \end{aligned}}
\end{equation}
In the second equality the ordinary \(\xi_0\)-trace
is trivial since \(Gx\) is integral and its trace
lies in \(\pp_E\). For the norm increment
both the trace and norm are in the ordinary range of
\(\eta_0\), by \(v_Lx=u\). The trace gives exactly
the cancelling phase. The norm gives \(N_{L/E}G/U\)
at order zero. It cannot be omitted.

Restoring \(w_E(R,\psi_P)\) gives \eqref{calc:260b} multiplied
by \(\varepsilon_*\), since
\(s_0(c-c^\sigma)/\gamma\in U_E^{a-i}\) as before.
For every change \(\alpha\) in \eqref{calc:263a}, the same \(c\)
remains ordinary for \(\chi\alpha\) on its true
midpoint. The new \(G-d_\alpha\) has identical leading
digit, so its norm in \eqref{calc:265b} has the same residue after
division by \(U\). The argument of \eqref{calc:264b} uses only
the non-strict range of \eqref{calc:260a}. Thus every minimizing
test has exactly the same additional sign.

The unramified correction in \eqref{calc:265a} contributes
\(\varepsilon_*^{2m+u}=\varepsilon_*\) at each of these
tests and contributes one at every scalar twist, whose
Swan is even. It preserves the determinant and all
conductors. On reversing the construction the relative
rank-two representation is changed by the unramified
restriction of \(\nu_*\). This does not change its
ordinary coefficient, hence does not change the sign
calculated at that presentation. Therefore applying
the correction twice gives the original marked data.
\end{proof}

\subsection{Arithmetic phases and recovery of the quadratic character}

\begin{proposition}[Arithmetic phases beyond the minimum]\label{calcs:E3.7}
Keep \(m>4i\), \(u\le L_0=m-2i\) and take \(Y\) from
\eqref{calc:259e}, corrected by \eqref{calc:265a} at equality. Allow every
character \(\alpha\) of \(E^\times=P^\times\) with
\(d=\Sw_E\alpha\le(L_0-1)/2\).
Then \eqref{calc:264b} remains valid, and
\begin{equation}\label{calc:266a}
\fitmath{.86\linewidth}{{\begin{aligned}
     S(Y,T_\alpha)&=2m+\max(u,2d),\\
     w_F(Y\otimes T_\alpha^\vee,\psi_F)
       &=\omega_{\rho\alpha^{-1}}(\gamma)^{-1}
                   w_E(\rho\alpha^{-1},\psi_E^\circ).
 \end{aligned}}}
\end{equation}
Thus when \(u<L_0\), the compact identity to be checked
on the next interval has exactly the form of \eqref{calc:263a},
although \(\rho\alpha^{-1}\) there has scalar leading term.
\end{proposition}
\begin{proof}
The proof of \eqref{calc:264b} only needs \(d<a-i\) and
\(\max(m,2h)-i-d>h\), and both hold throughout this
larger interval. At \(u=L_0\) every indicated test
is already covered by \eqref{calc:265a}. For \(u<L_0\) write
\(D_0=c-c^\sigma\) and use the notation of \eqref{calc:265a}.
Mackey gives the two factors over \(P\)
\begin{equation*}
\fitmath{.987\linewidth}{R\alpha^{-1},\qquad
                  R\eta_0(\alpha^\sigma)^{-1},}
\end{equation*}
where the second has been conjugated. Their Swans are
\(\max(u,2d)\) and \(2L_0\) by strict slopes.
Adding \(4i\) gives the first formula. The first root
in raw normalization is
\begin{equation*}
\fitmath{.987\linewidth}{(\det R)(s_0)^{-1}\alpha(s_0)^2\,
                      w_E(\rho\alpha^{-1},\psi_E^\circ).}
\end{equation*}
The rank-two representation \(R(\alpha^\sigma)^{-1}\)
has slope strictly below \(L_0/2\), so variation against
\(\eta_0\), whose raw ordinary coefficient is \(D_0\),
gives for the second root
\((\det R)(D_0)^{-1}\alpha(-D_0)^2 .\)
Here \(w_P(\eta_0,\psi_P)^2=1\) as before. Finally
\(s_0 D_0/\gamma\in U_E^{a-i}\), on which both
\(\det R\) and \(\alpha\) are trivial. This proves
\eqref{calc:266a}.

The first remaining interval for this construction is
\begin{equation}\label{calc:266b}
\fitmath{.86\linewidth}{(u+1)/2\le d\le(m-2i-1)/2.}
\end{equation}
There the angular digit and all pair Swans already agree.
The change \(G\mapsto G-d_\alpha\) used in \eqref{calc:263a} would
now have even valuation \(-2d\) in \(L\). Consequently
the four-element valuation basis of \eqref{calc:254a} no longer
follows from that change, and \eqref{calc:262a} cannot simply be
applied to the shifted coefficient. One can instead
retain the fixed subgroup \eqref{calc:263b} and its original odd
\(G\). The target in \eqref{calc:266a} uses the ordinary upper
scalar formula over \(E\), with no unknown Weil factor.
\end{proof}

\begin{proposition}[Recovery of the quadratic correction]\label{calcs:E3.8}
Assume \(m>4i\) and \(u\le m-2i\), and let \(Y\) be the construction of \eqref{calc:266a}, including the correction \eqref{calc:265a} at equality. For every character \(\alpha\) of \(E^\times\) with
\begin{equation}\label{calc:268a}
\fitmath{.86\linewidth}{d=\Sw_E\alpha<a,}
\end{equation}
both identities of \eqref{calc:266a} hold for the parameter \(T_\alpha\) of \(\tau_\alpha\).
\end{proposition}
\begin{proof}
Put \(L_0=m-2i\).

Write \(P=E,\ \psi^\circ=\psi_E^\circ,\ r=(L_0-1)/2\).
It remains to treat \(d=r+t\) with \(1\le t\le i\le r\).
Write \(s_0=z/f'(z)\), \(\eta_0=\chi/\chi^\sigma\),
and \(U=(c-c^\sigma)/s_0\) as in \eqref{calc:265a}. Then
\(v_E U=-L_0,\qquad s_0^2 U/\gamma\in U_E^{r+1}.\)
The latter is \eqref{calc:259d}--\eqref{calc:260b}.

\proofstep{1}{The lower-rank tests and the inducing field}\hypertarget{proofstep:5542400}{} 

For each character \(\lambda\) of \(E^\times\) of height
at most \(r\) use \(T_\lambda=\Ind_{P/F}(\chi\lambda)\)
by \eqref{calc:266a}. We will show
\begin{equation}\label{calc:268b}
\fitmath{.86\linewidth}{\begin{aligned}
 S(T_\lambda,T_\alpha)&=m+d,\\
 w_F(T_\lambda\otimes T_\alpha^\vee,\psi_F)
     &=\epsilon_\alpha\,(\alpha/\lambda)(\gamma)
                      w_E(\lambda/\alpha,\psi^\circ),
       \qquad \epsilon_\alpha^2=1 ,
 \end{aligned}}
\end{equation}
where the sign is independent of \(\lambda\).

Here is the equal-rank compact calculation for clarity.
We use the two opposite type functions at \(\psi_a\).
Their product on \(N_2 M_{E^\times}(1+\frP_2^a)\)
is \((\lambda/\alpha)(e)\) at the multiplier \(M_e\)
and it vanishes off this set. The original row is
\(e_2^t M_e\), and after the dual substitution
\(h=w_2\,{}^t g^{-1}\) the Fourier row is the transpose
of \(M_{e^{-1}}e_1\). Averaging the radical in each
integral averages these rows over the corresponding
multiplicative \(U_E^a\) cosets. Indeed the radical
moves each row or inverse column by relative order
at least \(a\), and field units already act transitively.
The quotient measures on these orbits are uniform by
invariance, and the character is trivial on \(U_E^a\).
The pairing is \([z](ex)\) on a row and column indexed
by \(e,x\). Thus the phase is the Tate phase of
\(\lambda/\alpha\) with character
\(\psi^\circ(\varpi^{-a}(\cdot)/z)\), up to the JPSS
central sign of the second input. Returning from
\(\psi_a\) to \(\psi_F\) adds
\((\lambda/\alpha)(\varpi^{2a})\), giving \eqref{calc:268b}.
An unramified variation of \(\lambda\) gives the compact Swan.

For clarity about the local inputs, first use only equality
of exponents for the two rank-two pairs, by Proposition~\ref{calcs:A2.5}.
Both quadratic inputs are minimal of the same odd Swan.
Their label quotient has height \(d>r\) for every
\(\lambda\) used here. In particular the compact Swan
\(m+d>m\) excludes the tame dual orbit by the compact
calculation of Lemma~\ref{calcs:E1.11}.
After the next paragraph both parameters are dihedral,
so the direct dihedral norm-integral comparison of Lemma~\ref{lem:two-dihedral} supplies the full signed \eqref{calc:268b} for every \(\lambda\).
This order of proof avoids assuming a signed primitive
pair theorem over an arbitrary ground field.

Take \(\lambda=1\). If \(T_\alpha|_{W_P}\) were irreducible,
its twist by \(\chi^{-1}\) would have slope at least
\(L_0\) by the conjugation argument of \eqref{calc:249a}.
Induction would then give \(S(T,T_\alpha)\ge2i+2L_0>m+d\).
Hence we can write
\begin{equation*}
\fitmath{.987\linewidth}{T_\alpha=\Ind_{P/F}(\chi\beta),
           \qquad \Sw_E\beta=d .}
\end{equation*}
Indeed the two characters after twisting the restriction
by \(\chi^{-1}\) are \(\beta\) and \(\beta^\sigma/\eta_0\),
where \(\eta_0\) has height \(L_0\). Their heights sum to
\(L_0+d<2L_0\). Choosing the smaller first gives height
\(d\), and the other has height \(L_0\).
This argument also proves the pair Swan in \eqref{calc:268a}
by \eqref{calc:253b} and strict slopes.

\proofstep{2}{Mellin inversion of the change of label}\hypertarget{proofstep:5545494}{} 

Let \(B\) be an ordinary coefficient of \(\beta\)
for \(\psi^\circ\), so \(v_E B=-d\). Put
\(U'=U-(s_0B)^\sigma/s_0,\qquad H=s_0^2 U'/\gamma .\)
Then \(U'\) is ordinary for \(\eta_0(\beta^\sigma)^{-1}\)
on \(U_E^{r+1}\) by \eqref{calc:265a} and \(r+1>d/2\).
In particular \(H\in U_E^{L_0-d}\).
In \eqref{calc:268b} the Mackey factors, after conjugating the second,
are those of \(\lambda\beta^{-1}\) and
\(\lambda\eta_0(\beta^\sigma)^{-1}\) for the raw
trace character. Varying the latter by \(\lambda\)
gives \(\lambda(s_0U')^{-1}\), by Tate averaging on
\(U_E^{r+1}\). Changing the former to \(\psi^\circ\)
costs \(\lambda(s_0)^{-1}\) in the ratio.
Dividing \eqref{calc:268b} by its value at \(\lambda=1\) therefore gives
\begin{equation}\label{calc:268c}
\fitmath{.86\linewidth}{\frac{w_E(\lambda\beta^{-1},\psi^\circ)}
       {w_E(\beta^{-1},\psi^\circ)}
    =\lambda(H)
      \frac{w_E(\lambda\alpha^{-1},\psi^\circ)}
           {w_E(\alpha^{-1},\psi^\circ)} .}
\end{equation}
The use of all these lower-rank comparisons removes any
need to guess the full inducing label.

In the Tate integrals on the shell of order \(-d\),
the multipliers are \(\lambda(x)^{-1}\).
Mellin inversion on \(\OO_E^\times/U_E^{r+1}\)
thus identifies the normalized sums on each class
for \(\beta\) at \(x\) and for \(\alpha\) at \(Hx\).
For \(\beta\) the class contributes precisely when
\(x+B\in\pp_E^{-r}\), since on \(U_E^{r+1}\)
the phase of the summand \(\beta(x)\psi^\circ(x)\)
varies by the additive character with coefficient \(B+x\).
There it is constant. Evaluating at \(x=-B\) and
\(x=-Be,\ e\in U_E^t\), and dividing gives
\begin{equation}\label{calc:268d}
\fitmath{.86\linewidth}{A=HB,\qquad
   (\beta/\alpha)(e)=\psi^\circ((B-A)(e-1))
                                  \quad(e\in U_E^t).}
\end{equation}
In particular \(A\) is ordinary for \(\alpha\) at
its true midpoint since \(t\le d/2\), and \(B\)
was ordinary for \(\beta\) there. This recovers both
the linear displacement and the needed nonlinear values.

\proofstep{3}{The norm correction}\hypertarget{proofstep:5547573}{} 

Set \(D_R=\det R,\ J_G=\Tr_{L/E}G,\ N_G=N_{L/E}G\),
and
\begin{equation*}
\fitmath{.987\linewidth}{E_G(x)=1-J_G x+N_G x^2,\qquad
 F(\theta)=\frac{w_E(\rho\theta^{-1},\psi^\circ)}
                 {w_E(\theta^{-1},\psi^\circ)^2}.}
\end{equation*}
For \((\theta,C)=(\alpha,A),(\beta,B)\) the upper
scalar formula gives
\(F(\theta)=\psi^\circ(J_G)\,\xi_0(G-C)^{-1}\theta(E_G(1/C)).\)
Write \(x=1/A,\ y=1/B\), so \(v_E(y-x)\ge L_0\).
Both norm arguments are in \(U_E^t\) since
\(v_E J_G\ge-r\) and \(v_E N_G=-u\ge-2r-1\).
Their quotient lies in \(U_E^{r+1}\), by the
same bounds applied to the difference.
Also \((1-yG)/(1-xG)\) has increment of \(L\)-order
at least \(2L_0-u\ge(u+1)/2\).
Consequently \eqref{calc:268d}, the ordinary law of \(\alpha\)
and the ordinary law of \(\xi_0\) give
\begin{equation}\label{calc:268e}
\fitmath{.86\linewidth}{\begin{aligned}
 F(\beta)/F(\alpha)&=D_R(H)\,\psi^\circ(\Delta),\\
 \Delta&=(y-x)\Tr_{L/E}\big(G^2/(1-xG)\big)\\
       &\hspace{8mm}+(B-A)(E_G(y)-1)+A(E_G(y)/E_G(x)-1)\\
       &=-N_G(y-x)\frac{1-J_G y+N_Gxy}{E_G(x)} .
 \end{aligned}}
\end{equation}
The last identity follows by putting the three terms
over the common denominator, using
\(\Tr(G^2/(1-xG))=(J_G^2-2N_G-xN_GJ_G)/E_G(x)\).
The central value in the first line comes from
\(B/A=H^{-1}\).

Put \(\epsilon=1\) for \(u<L_0\), and
\(\epsilon=\varepsilon_*\) of \eqref{calc:265a} for \(u=L_0\).
Then \(\psi^\circ(\Delta)=\epsilon\). Indeed only
\(u=L_0\) can contribute. In that case
\(y-x=(H-1)/A\equiv -1/U\pmod{\pp_E^{L_0+1}} .\)
The part \(s_0^2 U/\gamma-1\) gains \(r+1+d>L_0\)
after division by \(A\), and
\((s_0B)^\sigma/(s_0 A)\) reduces to one by total
ramification and \(A/B=H\). The last fraction in \eqref{calc:268e}
is principal, and the residue has characteristic two.
This proves the asserted sign.

Finally divide \(w_F(Y\otimes T_\alpha^\vee)\) by
\(w_F(T\otimes T_\alpha^\vee)^2\). The unramified correction
in \eqref{calc:265a} is invisible since the pair Swan is even.
Induction cancels the constants and the two raw Mackey
ratios give
\begin{equation*}
\fitmath{.987\linewidth}{D_R(s_0)^{-1} F(\beta)\,
             D_R(s_0 U')^{-1}\epsilon
          =D_R(\gamma)^{-1} F(\alpha).}
\end{equation*}
For the second ratio the calculation of \eqref{calc:265b} applies
with \(U'\) and \(\eta_0(\beta^\sigma)^{-1}\) in place of
\(U,\eta_0\), dividing by the rank-one square.
Indeed \(G/U'\) has order \(2L_0-u\) in \(L\), so
\(\xi_0(1+G/U')\) is trivial by the trace of an integral
element. The trace and norm increments have order
at least \(r+1\) over \(E\). The trace cancels the fixed
additive phase, and the norm gives
\(\psi^\circ(-N_G/U')=\epsilon\) since \(U'/U\) is principal.
Thus the two possible signs in the product cancel exactly.
Multiplication by the square of \eqref{calc:268b} with \(\lambda=1\)
proves \eqref{calc:268a}. Together with \eqref{calc:267a} this gives the full
signed compact comparison for every indicated test.
\end{proof}

\begin{proposition}[Arithmetic phases at the remaining quadratic tests]\label{calcs:E3.9}
Keep \(m>4i,\ L_0=m-2i=2r+1,\ u\le L_0\), and take
\(Y\) as in \eqref{calc:266a}. Write \(D_R=\det R\) and use \eqref{calc:268a}
for the other notation. Let \(T'\) be irreducible of
rank two, with \(S(T,T')=m+d,\ d\ge a\).
For \(\Sw_E\lambda\le r\) put
\begin{equation*}
\fitmath{.987\linewidth}{J(\lambda)=w_F(T_\lambda\otimes(T')^\vee,\psi_F),\qquad
 K(\lambda)=\lambda(\gamma)\,J(\lambda)/J(1).}
\end{equation*}
These definitions are entirely on the arithmetic side.
For \(d>u\) one has the product
\begin{equation}\label{calc:271a}
\fitmath{.86\linewidth}{{w_F(Y\otimes(T')^\vee,\psi_F)=
                    J(1)\,J(D_R).}}
\end{equation}
In particular this covers every such test when \(u<a\).
For \(a\le d\le u\), there exists an \(E\)-character
\(\alpha\) of height \(d\) such that
\begin{equation*}
\fitmath{.987\linewidth}{K(\lambda)=
  \frac{w_E(\lambda\alpha^{-1},\psi^\circ)}
       {w_E(\alpha^{-1},\psi^\circ)}\qquad
             (\Sw_E\lambda\le r).}
\end{equation*}
For any such character the answer is
\begin{equation}\label{calc:271b}
\fitmath{.86\linewidth}{{\frac{w_F(Y\otimes(T')^\vee,\psi_F)}{J(1)^2}
          =D_R(\gamma)^{-1}
            \frac{w_E(\rho\alpha^{-1},\psi^\circ)}
                 {w_E(\alpha^{-1},\psi^\circ)^2}.}}
\end{equation}
The role of \(\alpha\) here is only to encode the variation
of the quadratic pair. It need not give a test label on
the type group of \(T\).
\end{proposition}
\begin{proof}
To prove this, put \(W=\chi(T'|_{W_P})^\vee\), with \(P=E\).
Its Swan is \(L_0+d\) by induction. If it is irreducible
its slope is at least \(L_0\) by conjugation. If split,
its two heights either coincide above \(L_0\), or have
maximum \(L_0\), by \(W^\sigma=W\eta_0^{-1}\).
In particular every slope is strictly greater than \(u/2\).
The quartic pair Swan is \(2m+2d\) and the unramified
correction in \eqref{calc:265a} is invisible. For \(d>u\) every
slope of \(W\) is strictly greater than \(u\), including
when \(u=L_0\). Apply \cite[4.6]{DeligneHenniart} to
\(R-1-D_R\) against \(W\), using \(u/2\) as the bound
on the slopes of the virtual representation. This gives
\(w_P(RW,\psi_P)=w_P(W,\psi_P)\,w_P(WD_R,\psi_P).\)
Now \eqref{calc:266a} identifies \(T_{D_R}\) and induction proves \eqref{calc:271a}.

Suppose \(a\le d\le u\) and \(d<L_0\). Necessarily
\(T'=\Ind_{P/F}(\chi\beta)\) with
\(\Sw_E\beta=d\), by the same slope
argument. We use \(B,U',H\) of \eqref{calc:268a} and put
\(A=HB,\ t=d-r\). Here \(1\le t\le r\) and
\(H\in U_E^{L_0-d}\), exactly as before. Prescribe
\begin{equation*}
\fitmath{.987\linewidth}{\alpha(e)=\beta(e)\psi^\circ((A-B)(e-1))
                                      \qquad(e\in U_E^t).}
\end{equation*}
This is multiplicative since \(v_E(A-B)\ge1-2t\).
Extend to \(E^\times\) arbitrarily. The midpoint law
holds with \(A\) as \(t\le d/2\), hence the height is \(d\).
By Mackey and the variation at \(U'\),
\begin{equation*}
\fitmath{.987\linewidth}{K(\lambda)=\lambda(H)^{-1}
             \frac{w_E(\lambda\beta^{-1},\psi^\circ)}
                  {w_E(\beta^{-1},\psi^\circ)}.}
\end{equation*}
The class sums in \eqref{calc:268c}--\eqref{calc:268d} now give the asserted
Tate ratio in the reverse direction. In fact the support
of the \(\beta\) sum is \(-B U_E^t\) and multiplication
by \(H\) carries it to \(-A U_E^t\), preserving the
normalized summands. Conversely Mellin inversion recovers
the displayed restriction for every solution. All the
bounds in \eqref{calc:268e} use only \(r<d\le2r,\ u\le L_0\).
The same calculation of the two ratios proves \eqref{calc:271b}.

It remains to handle \(d=u=L_0\). Both slopes of \(W\)
are \(L_0\). There is a quadratic étale algebra
\(E'/E\), split or unramified, and
\(W=\Ind_{E'/E}\theta\), with both heights
\(L_0\) in the split case and height \(L_0\) in the
unramified case. To see this when \(W\) is irreducible,
normalize by an unramified twist and use the finite
quotient of \(W_F\) cutting out \(W\) and \(W^\sigma\)
over \(P\). Its last positive group over \(P\), at
upper jump \(L_0\), is also the last lower group over
\(F\), since \(L_0>i\) and lower numbering is compatible
with subgroups. As in Proposition~\ref{calcs:E1.2}, wild inertia centralizes
it. In particular a wild lift of \(\sigma\) fixes it
pointwise. The relation \(W^\sigma=W\eta_0^{-1}\)
and the nontrivial last digit of \(\eta_0\) force
two distinct lines on this group. Inertia preserves
each line since tame inertia has odd order in the
finite quotient. Thus Frobenius exchanges them by
irreducibility, giving the unramified induction.
More explicitly, for an ordinary coefficient \(C\) of
\(\theta\) at \(\psi^\circ\circ\Tr_{E'/E}\)
we have
\begin{equation*}
\fitmath{.987\linewidth}{\Tr_{E'/E}C\equiv U
                               \pmod{\pp_E^{1-L_0}} .}
\end{equation*}
Indeed after restriction to \(E'\) the two lines are
identified as an unordered pair, and the inertia lift
fixes every digit on the last grade over the unramified
extension as well. Translation by the nonzero digit
must exchange the two lines. This proves the trace
congruence in residue characteristic two.

Put \(-A=s_0^2 N_{E'/E}(C)/\gamma\), of order \(-L_0\).
Tate variation on \(U_{E'}^{r+1}\) gives
\(K(\lambda)=\lambda(-A)^{-1}\).
Any character \(\alpha\) ordinary at \(A\) on \(U_E^{r+1}\)
works, and conversely the variation fixes its ordinary
coefficient modulo \(\pp_E^{-r}\).
The calculation of \eqref{calc:265b} over \(E'\) gives
\begin{equation*}
\fitmath{.987\linewidth}{\frac{w_F(Y\otimes(T')^\vee,\psi_F)}{J(1)^2}
  =D_R(s_0^2 N_{E'/E}C)^{-1}
        \psi^\circ\big(-N_G\Tr_{E'/E}(1/C)\big).}
\end{equation*}
In the unramified case the local rank-two restriction
law retains \(G\) and \(N_G\) at the trace additive
character. Its unramified label correction is trivial
on the principal unit \(1+G/C\), and the central value
is \(D_R\circ N_{E'/E}\). All induction constants cancel
in this degree-zero ratio. Finally
\begin{equation*}
\fitmath{.987\linewidth}{\Tr_{E'/E}(1/C)
       \equiv U/N_{E'/E}C
       \equiv -1/A\pmod{\pp_E^{L_0+1}}}
\end{equation*}
by \(s_0^2 U/\gamma\in U_E^{r+1}\).
Applying the same equality calculation to \(\alpha^{-1}\)
at \(-A\) proves \eqref{calc:271b}.
\end{proof}

\subsection{Equal depths and the minimizing sign}

\begin{proposition}[Signed comparisons at equal Swan]\label{calcs:E3.10}
Keep \eqref{calc:269c}. For every supercuspidal \(\tau'\) of Swan
\(m\), with parameter \(T'\), one has
\begin{equation}\label{calc:272a}
\fitmath{.86\linewidth}{{\gamma_F(\Pi\times(\tau')^\vee,\psi_F)
      =\gamma_F(Y\otimes(T')^\vee,\psi_F).
       }}
\end{equation}
In particular the comparison extends through the point
where the two quadratic ordinary coefficients cease to
determine the same character on the ordinary subgroup.
\end{proposition}
\begin{proof}
Indeed their polynomial difference divided by \(\varpi\)
has order \(v\ge0\) in Proposition~\ref{calc:270}. If \(v\ge a\), including
infinity, \eqref{calc:263a} replaces the test by the same coefficient
with the field label, and \eqref{calc:268a} applies.
Otherwise \(d=m-v\ge a\). Lemma~\ref{calcs:A2.2}
at distance \(v+2\) gives compact Swan \(4a-v-2=m+d\),
which excludes the tame dual orbit. Thus
Proposition~\ref{calcs:A2.5} gives \(S(T,T')=m+d\). We use \(J,J_N\)
from \eqref{calc:271a}, \eqref{calc:270e}, respectively, with \(L_0=2r+1\).
We claim
\begin{equation}\label{calc:272b}
\fitmath{.86\linewidth}{J(1)^2=J_N(1)^2,\qquad
  J(\lambda)/J(1)=J_N(\lambda)/J_N(1)
                   \quad(\Sw_E\lambda\le r).}
\end{equation}
The first assertion is exactly the squared theorem.
If \(d<L_0\), the proof of \eqref{calc:271a} forces \(T'\) to be
induced from \(P\). Every \(T_\lambda\) in question is
dihedral by \eqref{calc:266a}, so the signed dihedral comparison gives
the second assertion. We give a different argument for
\(d\ge L_0\) which includes a possible primitive test.

\proofstep{1}{Variation descent without square roots}\hypertarget{proofstep:5558684}{} 

Let \(K/F\) be unramified quadratic, \(E_K=EK\).
Take a character \(\widetilde\lambda\) of \(E_K^\times\)
restricting to \(\lambda\) and of height at most \(r\).
This exists by extension modulo \(U_{E_K}^{r+1}\).
On the arithmetic side \(W=\chi(T'|_{W_E})^\vee\)
has all slopes \(\ge L_0>2r\), by \eqref{calc:271a}.
Put \(\zeta\) for the unramified quadratic character of
\(E^\times\). The induction of \(\widetilde\lambda\)
has determinant \(\zeta\lambda\) and slopes at most \(r\).
\cite[4.6]{DeligneHenniart}, applied to this induction minus
\(1+\zeta\lambda\) against \(W\), and induction of the
ratio from \(E_K\), give
\begin{equation*}
\fitmath{.987\linewidth}{\frac{w_{E_K}(W_{E_K}\widetilde\lambda)}
      {w_{E_K}(W_{E_K})}
    =\frac{w_E(W\zeta\lambda)}{w_E(W\zeta)}
    =\frac{w_E(W\lambda)}{w_E(W)}
    =\frac{J(\lambda)}{J(1)} .}
\end{equation*}
The unramified twist cancels by equality of conductors.
Here additive characters are the raw trace pullbacks.
By \eqref{calc:266a} over \(K\), the left side is the ratio of the
rank-two pair factors over \(K\) with first compact label
changed by \(\widetilde\lambda\) and second input fixed.
Indeed the lifted first test uses the same \(\gamma\),
and the inducing coefficient \(c\) of \eqref{calc:259d} remains
ordinary under unramified norm pullback. The local
unramified restriction law supplies both lifted labels.
The lifted types are still ramified of odd Swan \(m\),
since the base extension is unramified and the change of
label has height at most \(r<a\). They are twist-minimal
by oddness. Proposition~\ref{calcs:A2.4} over \(K\)
thus identifies this ratio with its compact counterpart.

We check explicitly that the latter counterpart descends.
Return to \(c=Q/Z\) of Proposition~\ref{calc:270}, and put
\(n=\lfloor d/2\rfloor+1\). On \(U_{E_K}^n\) the
lift of \(\theta\) formed with the two lifted type
characters equals \(\theta\circ N_{E_K/E}\).
Here is the precision check. Write \(e\mapsto e'\) for
affine substitution of \(z'\) for \(z\), now over \(K\),
and \(\sigma_K\) for the unramified involution. Then
\begin{equation*}
\fitmath{.987\linewidth}{M_e-M_{e'}\in\frP_{2,K}^{n+v},\qquad
   M_{(ee^{\sigma_K})'}-M_{e'(e')^{\sigma_K}}
                    \in\frP_{2,K}^{2n+v}.}
\end{equation*}
The first bound follows by the coefficient of \(z\) in
\(e-1\). For the second, only the product of the two
increments incurs an error, of relative degree at least
\(v\) by the same matrix bound. Here \(n+v\ge a\) and
\(2n+v\ge m+1\). Therefore the ordinary character on
\(M_e M_{e'}^{-1}\) over \(K\) is the ground ordinary
character on the corresponding quotient for \(ee^{\sigma_K}\).
Indeed in multiplying by the conjugate the two linear
traces add, the product error has grade at least \(2a\),
and conjugation of an error by a unit congruent to one
in grade \(n\) changes it only in grade \(2n+v\).
The field factors descend by the unramified norm formula,
whose extra sign is one on units. This proves the asserted
restriction. In particular \(-c\) is still ordinary on
this midpoint, since the quadratic error in the unramified
norm has grade \(2n>d\).

Apply \eqref{calc:270e} over \(K\) and over \(F\). In both cases the
Tate variation at height at most \(r<d/2\) evaluates the
varying character inversely at \(-c\). Including the factor
at \(\gamma\), the lifted answer is
\(\widetilde\lambda(-\gamma c)^{-1}=\lambda(-\gamma c)^{-1}\),
the ground answer. This proves \eqref{calc:272b}.

\proofstep{2}{Matching the signed pair factors}\hypertarget{proofstep:5562035}{} 

When \(d>u\), use \eqref{calc:272b} with \(\lambda=D_R\), whose
height is at most \((u-1)/2\le r\). The products following
\eqref{calc:270e} and in \eqref{calc:271a} coincide. When \(a\le d\le u\),
\eqref{calc:270e} and \eqref{calc:272b} show that \(\alpha=\theta^{-1}\)
is an allowed character in \eqref{calc:271b}, for any extension from
the stated unit group. Thus \eqref{calc:270b} and \eqref{calc:271b} coincide,
also when \(d=u=L_0\). The pair Swans agree by \eqref{calc:249b}
and the Euler factors are trivial. This proves \eqref{calc:272a}.
\end{proof}

\begin{proposition}[The minimizing sign in the shallow tensor range]\label{calcs:E3.11}
In the tensor construction \eqref{calc:259c}, assume \(i>m/4\) and \(2u<m\), allowing \(i=m/3\) for primitive \(T\). The quotient of the arithmetic and compact minimizing phases is constant throughout the minimizing locus and is a sign. Correcting by the corresponding unramified character gives \eqref{calc:259b} and every signed minimizing comparison. The correction is involutive on marked presentations. The sign is one under the additional conditions \eqref{calc:273l}. Together with the induced construction, this gives a bijection on classes for \(2u<m\), preserving the determinant, all standard twists, every rank-two Swan, and every signed rank-two factor of odd pair Swan.
\end{proposition}
\begin{proof}
Keep \eqref{calc:259c}, with the break \(l\) of \(E/F\) as in
\eqref{calc:259a}, and assume
\(i>m/4,\qquad 2u<m,\qquad q=\lfloor m/4\rfloor .\)
This includes primitive \(T\). Put \(A=\Ad^0T\),
\(B=A-\kappa_E,\ D=N_{E/F}(\gamma-\gamma^\sigma)\),
and \(W(V)=V-1-\det V\) for rank two. Set
\(Q(R)=\kappa_E(-1)(\det R)(D)\,w_F(BR).\)
Then \(Q(R)\) is a sign. Multiplying \eqref{calc:259c} by the unramified
character with value \(Q(R)\) at a uniformizer gives \eqref{calc:259b}
and the signed comparison at every minimizing test.
The correction is its own inverse on marked presentations.
More precisely, the uncorrected arithmetic root divided by
\eqref{calc:267a} is \(Q(R)\) throughout \(d\le q\). At the nonminimal
tests in this range the pair Swan is even and an unramified
sign leaves this quotient unchanged.

Indeed, every \(\alpha\) of height \(d\le q<i\le l\)
descends uniquely as \(\alpha=\nu_E\) from the same height
on \(F\), by the shallow Weil quotient in \eqref{calc:259a}. Its action
on the compact test is the determinant twist by \(\nu\),
since the determinant increment on \(1+\frP_2^a\)
has grade at least \(\lceil a/2\rceil>q\). Write
\(\mu=\nu^{-1}\). For \(V=R\mu\), \eqref{calc:267a} becomes
\((\det V)(D)^{-1}w_E(V_E,\psi_F\Tr)\).
Induction and \(\lambda(E/F)^2=\kappa_E(-1)\) give
exactly \(Q(V)\) as quotient. We prove
\begin{equation}\label{calc:273a}
\fitmath{.86\linewidth}{Q(R\mu)=Q(R)\qquad(\Sw\mu\le q).}
\end{equation}
Then \(R^\vee=R(\det R)^{-1}\) is among these twists.
Duality gives \(Q(R)Q(R^\vee)=1\), since
\(\det(BR)(-1)=1\). The correction acts once at odd
pair Swan, and leaves all standard factors and the
determinant unchanged. An unramified quadratic twist of
\(R\) preserves \(Q(R)\) by \eqref{calc:273a}, proving the inverse assertion.

\proofstep{1}{The scalar input over the unramified quadratic}\hypertarget{proofstep:5565294}{} 

Let \(K/F\) be unramified quadratic, using the trace
additive character. The local unramified lifting calculation
for the rank-two input gives the same coefficient \(\gamma\)
over \(K\). Thus the signed rank-two theorem over \(K\)
in Proposition~\ref{calcs:A2.4}
and Lemma~\ref{calcs:A2.3} gives
\begin{equation}\label{calc:273b}
\fitmath{.86\linewidth}{w_K(B_K(\nu-1))=\nu(D)^{-1}\qquad
                             (\Sw\nu\le q).}
\end{equation}
Indeed the common-group self-pair for \(T_K\nu,T_K^\vee\)
has label \(\nu_{EK}\) and additive character scaled from
the raw trace by \(1/(\gamma-\gamma^\sigma)\).
Divide by its value at one and use induction for the
summand \((1+\kappa_E)\nu\). In particular all multiplicative
second and third differences in this range are one.

We also need the third difference
\begin{equation}\label{calc:273c}
\fitmath{.86\linewidth}{w_K(B_K(\nu_1-1)(\nu_2-1)(\nu_3-1))=1}
\end{equation}
when \(m=4q+3,\ q\ge2,\ \Sw\nu_1=q+1<i\),
and the other heights are at most \(q\).
Here \(a=2q+2\). Write \(C\) for an ordinary coefficient
of \(\nu_1\). On grade \(a\) the twist adds \(C\) to
\(\gamma\), since the trace increment has grade \(q+1\)
and the determinant term has higher grade. Conjugate by
\(1+Y\), with \(Y=\pm\varpi^a C e_{12}\) in the basis
\(1,z\), choosing the direction to remove that increment.
Indeed \(Y\) has chain grade \(a-1\), and
\([e_{12},M_z]\) has diagonal \(1,-1\) and upper-right
entry \(\Tr z\). Consequently the new
coefficient agrees with \(\gamma\) modulo
\(\frP_2^{1-a}\). This conjugation normalizes the
full inducing group. On field units the commutator has
grade at least \(a\), and on \(z\) the multiplicative
commutator agrees modulo grade \(a\) with
\(1\pm\varpi^a C/z\), a field unit. The inverse works
identically. For \(x\in U_{EK}^2\) the linear commutator
\([Y,x]x^{-1}\) has zero trace against \(\gamma\) by
cyclicity, and the higher terms have grade at least \(2a\).
Hence the common-group label is \(\nu_{1,EK}\delta\)
with \(\Sw\delta\le1\). The same \(\delta\)
works on further twisting by either lower character.

For a product \(\beta\) of these lower characters the only
possible error in the affine formula \eqref{calc:273b} at \(\nu_1\beta\),
apart from a fixed constant, is the Tate quotient from
\(\delta\) against \((\nu_1\beta)_{EK}\). The latter has
height \(q+1\) since \(q+1<l\). At this height \(1<(q+1)/2\),
so the quotient is \(\delta(c_1+c_\beta)^{-1}\) with
coefficients in the same additive normalization. The
two lower increments have relative grade at least one,
hence their mixed difference lies in \(U_{EK}^2\).
The second difference of this error is one. This proves
\eqref{calc:273c}.

\proofstep{2}{A cubic variation identity}\hypertarget{proofstep:5568159}{} 

In a local field with additive conductor ideal \(\pp\)
let \(\lambda\) have height \(h\) and ordinary coefficient \(c\).
For a rank-two odd-Swan input of slope \(r<h\) let \(X\)
be its compact coefficient with label \(\xi\), trace \(p\),
norm \(n\). Then
\begin{equation}\label{calc:273d}
\fitmath{.86\linewidth}{w(\lambda W(V))=
    \xi\left(\frac{c+p}{c+X}\right)
      \lambda\left(1+\frac n{c(c+p)}\right)^{-1}
             =: H_\lambda(X,\xi).}
\end{equation}
Indeed use the upper rank-two formula of \eqref{calc:258a} divided
by the two Tate factors. For this use of the Tate quotient, average over the upper
half and compare at the displaced centre. At an even height
\(h=2k\), changing the unit variable by \(1+t\) in grade \(k\)
changes the additive multiplier by the linear phase of
\((c+p)t\). The additional determinant character contributes
the inverse phase of \(pt\), leaving the identical middle
sum as at \(c\). The determinant is ordinary at
\(p\) on grade \(\lceil h/2\rceil\), by restriction of
the compact label. The Tate quotient for
\(\lambda\det V\) relative to \(\lambda\) is
\(\psi(p)\lambda(1+p/c)^{-1}(\det V)(c+p)^{-1}\).
At even \(h\) the same middle sum remains after translation
of the centre, since the additional character is ordinary
on the middle grade and the leading coefficient is unchanged.

We also use the right side formally with two scalar
coefficients \(X=(x_1,x_2)\), label
\(\xi=(\beta_1,\beta_2)\) on the split algebra.
Then \eqref{calc:273d} is \(w(-\lambda(\beta_1-1)(\beta_2-1))\)
by the same Tate quotient. A third use is with \(X\)
an ordinary coefficient of a scalar \(\xi\) over the
unramified quadratic, trace and norm taken there. This
last use requires only the displayed expression.

Let \(r_1,r_2\) be \(r,r\) in the first case, the two
scalar heights in the second, and the common scalar height
in the third. For \(\beta_3\) of height \(r_3<h\) put
\(d=c_{\beta_3}\), \(k_j=h-r_j>0,\ S=k_1+k_2+k_3\),
\(k_*=\min k_j\). We use coefficient zero at tame height.
If \(S+k_*>h\), then
\begin{equation}\label{calc:273e}
\fitmath{.86\linewidth}{H_{\lambda\beta_3}/H_\lambda=\psi(-nd/c^2).}
\end{equation}
There is a simultaneous version. Take \(\lambda'=\lambda\zeta\)
with \(\Sw\zeta\le h-\Delta,\ \Delta>0\),
and centre \(c'=c+c_\zeta\). If \(S+k_*+\Delta>h\), then
\begin{equation}\label{calc:273f}
\fitmath{.86\linewidth}{\frac{H_{\lambda'\beta_3}/H_{\lambda'}}
      {H_{\lambda\beta_3}/H_\lambda}
          =\psi\big(-nd((c')^{-2}-c^{-2})\big).}
\end{equation}
Here are the estimates. Measure extension orders in base
units and write \(U(c)=1+n/(c(c+p)),\ V(c)=(c+p)/(c+X)\),
\(D_d f(c)=f(c+d)/f(c)\). In the two embeddings
\(D_dV-1\) starts with \(-\bar Xd/c^2\), of orders
at least \(k_{3-j}+k_3\) for \(j=1,2\).
\(D_dU-1\) starts with \(-2nd/c^3\), of order at least
\(S\), and \(U(c+d)-1\) starts with \(n/c^2\), of
order at least \(k_1+k_2\). All omitted terms gain
at least \(k_*\) by the geometric series. Taking a
further multiplicative difference \(c\mapsto c'\)
gains \(\Delta\) on each bound and on each error,
by the same expansions in \(1/c\). Under the stated
inequalities the differences to be read by \(\xi,\lambda, \beta_3\) have orders strictly above half their respective
heights. For instance
\(2(k_{3-j}+k_3+\Delta)>r_j\) and
\(2(k_1+k_2+\Delta)>r_3\). In \eqref{calc:273f} there is also
\(\zeta(D_dU(c'))^{-1}\), ordinary since
\(2S>h-\Delta\). For \eqref{calc:273e} set \(\Delta=0\) in the bounds
and omit this factor. Thus the \(\xi\)-term contributes
\(-2nd/c^2\) to the additive phase and the inverse
\(\lambda\)-term contributes \(2nd/c^2\). In \eqref{calc:273f} take
their differences at \(c',c\), with the \(\zeta\)-term
supplying the change in the multiplier from \(c\) to \(c'\).
Every error has positive order by \(S+k_*+\Delta>h\).
Only the inverse \(\beta_3\)-term remains, proving both formulas.

\proofstep{3}{The adjoint constituents and the required precision}\hypertarget{proofstep:5572110}{} 

For induced \(T\), write \(P/F\) for its inducing field
and \(\theta=\chi/\chi^\sigma\). Then
\begin{equation*}
\fitmath{.987\linewidth}{B=(\kappa_P-\kappa_E)+\Ind_{P/F}\theta,
                \qquad L_0=\Sw_P\theta=m-2i\ge m/3 .}
\end{equation*}
For primitive \(T\), \(A=\Ind_{J/F}\lambda\)
for a tame cubic \(J/F\), since the three nontrivial
wild eigenspaces in the adjoint are lines permuted
transitively. Its height on \(J\) is \(e(J/F)m/3\).
The other term is \(-\kappa_E\), of height \(l\ge m/3\).
All these descriptions commute with unramified quadratic
extension, and \(JK/K\) is cyclic, since a totally
ramified tame cubic is cyclic over a field containing
the cube roots of unity.

When \(3i<m<4i\) we need
\begin{equation}\label{calc:273g}
\fitmath{.86\linewidth}{l=i,\qquad \Sw(\kappa_P\kappa_E)\le4i-m.}
\end{equation}
To see this, use \eqref{calc:103c} with \(m,i\) in place of \(b,j\).
For the traces and norms of the arithmetic and compact
coefficients it gives \(v(\Delta p)\ge-i\),
\(v(\Delta n/n)\ge q+1\). The arithmetic discriminant
\(p_A^2-4n_A\) has order \(i-m\). If \(i<2e\),
then \(v(p_A)=(i-m)/2\) and
\(v(\Delta p/p_A)\ge(m-3i)/2>0\).
Normalize the two discriminants by \(p_A^2,p_N^2\)
respectively. Their quotient is one modulo grade
\(2e-i+(m-3i)\), since \(q+1\ge m-3i\) and
\(e\ge(m-3i)/2\). In particular \(l=i\).
If \(i=2e\), use the raw discriminants.
The terms \(2p_A\Delta p,(\Delta p)^2,4\Delta n\)
all have relative order at least \(m-3i\) and again
\(l=i\). The quadratic defect bound in the two cases
gives \eqref{calc:273g}.

In a monomial term \(\Ind_{M/F}\lambda\)
take all arguments over \(M\) by restriction and use
induction in virtual dimension zero. We use normalized
additive characters, compatible with unramified extension.
Over a tame field the heights and bounds scale by the
ramification index. Over \(P\) they stay unchanged below
\(i\). All the following uses of \eqref{calc:273e} have \(h\ge m/3\)
in ground units. For the two quadratic characters of
\eqref{calc:273g} use \eqref{calc:273f} with \(h=i,\ \Delta=m-3i\).
For \(W(R)\) take \(r_1=r_2=u/2,\ r_3\le q\).
For a split pair take all heights at most \(q\), or
one height \(q+1\) and the other two at most \(q\) when
\(m=4q+3\) and \(q+1<i\). In each case
\(r_1+r_2+r_3+\max r_j<m\le3h+\Delta,\)
where \(\Delta=0\) in \eqref{calc:273e}. This is the required bound.
It holds also for the formal unramified expression with
all heights at most \(q\).

We first show over \(K\) that
\begin{equation}\label{calc:273h}
\fitmath{.86\linewidth}{w_K(B_K W(R_K)(\beta-1))=1
                         \qquad(\Sw\beta\le q).}
\end{equation}
Write \(n\) for the norm of the rank-two coefficient
of \(R_K\), and put \(b_1=(u+1)/2,\ b_2=(u-1)/2\).
If \(u+q<2m/3\), the monomial terms of
height at least \(m/3\) are already trivial in \eqref{calc:273e}.
In the case \eqref{calc:273g} the exponent has order at least
\(2i-u-q+(m-3i)=m-i-u-q\) in \eqref{calc:273f}, which is positive
whenever \(u+q<2m/3\). This also handles \(u=1\).
Thus take \(u+q\ge2m/3\) and \(u\ge3\).
If \(b_1=q+1=i\), then \(m=4i-1,\ u=2i-1\).
The term over \(P\) has \(L_0=2i-1\) and vanishes.
For \eqref{calc:273f} use
\(v((c')^{-2}-c^{-2})\ge2i+(i-1)>u+q\).
This settles this case directly. In every other case
\(b_1<i\), and when \(b_1=q+1\) the small cases
\(q=0,1\) have already been disposed of.

Choose scalar characters \(\beta_1,\beta_2\) of
heights \(b_1,b_2\) with ordinary coefficients of product
\(n\), prescribing them on the true ordinary subgroups
and extending. We can apply \eqref{calc:273c} or \eqref{calc:273b} to
\(\beta_1,\beta_2,\beta\). Its split expression is the
inverse of \eqref{calc:273h} by \eqref{calc:273e}--\eqref{calc:273f}, provided the norm \(n\)
and the product of the scalar centres still agree to
the required precision on restriction. Over the ground
field this holds by construction. We give the two
transfer checks, writing the base as \(k=K\).

\noindent\(\bullet\)\enspace For a tame cyclic cubic \(M/k\) put \(s=e(M/k)\).
  The pullbacks of the scalar characters have the same
  coefficients for the trace character, by the ordinary
  norm expansion. The rank-two coefficient norm \(n_M\)
  agrees with \(n\) to relative precision \(>su/4\).
  Indeed its class modulo
  \(U_M^{\lfloor su/4\rfloor+1}\) is characterized by the
  scalar variations of heights at most \(\lfloor su/4\rfloor\)
  in the rank-two standard computation. Hence it is
  Galois invariant in this quotient. For twists from \(k\)
  of height at most \(\lfloor u/4\rfloor\), induction and
  \cite[4.9]{DeligneHenniart} against the tame permutation
  minus three give \(N_{M/k}n_M\equiv n^3\) to relative
  precision \(>u/4\). Thus \((n_M/n)^3\equiv1\) to
  relative precision \(>su/4\). To fix the leading digit, take
  \(\lambda\) of height \(u\) with arbitrary centre \(c\) of
  order \(-u\). Its norm lift has centre \(c\) by tame
  norm expansion. Formula \eqref{calc:273d} gives
  \(\psi_k(n/c)\) and \(\psi_M(n_M/c)\), respectively:
  both arguments there are ordinary, with linear phases
  \(2n/c,-n/c\) over \(k\) and likewise over \(M\);
  the errors gain at least half the height.
  By induction and \cite[4.9]{DeligneHenniart} against
  \(\lambda\), the second value is the cube of the first,
  since the two virtual factors are \(W(R_k)\) and the
  tame permutation minus three, with \(u/2+0<u\).
  The residue of \(n_M/n\) is Galois fixed. Its trace
  as an integral element reduces to three times that
  residue, so varying \(n/c\) gives residue one by trace
  duality. Cubing on principal units is invertible. This proves the assertion. The required
  precision is \(s(u+q-2m/3)<su/4\).

\noindent\(\bullet\)\enspace For \(P k/k\), still denoted \(P/k\), let
  \(t=u+q-2L_0\). Only \(t\ge0\) requires attention.
  Write the normalized additive character on \(P\)
  as the raw trace scaled by \(s_P\), and let \(c_\kappa\)
  be an ordinary centre for \(\kappa_P\).
  The inequalities
\begin{equation*}
\fitmath{.987\linewidth}{t<u/4,\quad 2t<b_2,\quad b_1+t<i,\quad u/2+t<i}
\end{equation*}
follow from \(2u<m,\ i\le m/3,\ q\le(m-1)/4\)
  and integrality. Indeed \(4t-u=3u+4q-8L_0<-1\),
  and \(b_1+t\le m-1-2L_0\le i-1\).
  We use all scalar twists of height at most \(t\).
  Induction for \(R_P\) and the ordinary scalar law for
  \(R\), followed by 4.9 against \(\kappa_P\) with
  \(R-2\) and the twist minus one, give
\begin{equation*}
\fitmath{.987\linewidth}{N_{P/k}n_P\equiv n(c_\kappa/Ns_P)^2
                                   \pmod{U_k^{t+1}} .}
\end{equation*}
In the same way a scalar centre \(x_j\) of height
  \(b_j\) gives \(N x_{j,P}\equiv x_j c_\kappa/Ns_P\)
  modulo \(U_k^{t+1}\), by the Tate variation at
  \(t<b_j/2\). Here \(n_P,x_{j,P}\) refer to the
  normalized character. Thus the two norms agree.
  On units the norm detects every relative grade
  through \(t<i\), since on each positive grade below
  \(i\) the quadratic norm term dominates the trace and
  is bijective on residues. The residue norm also squares.
  This proves the needed agreement through \(t\).

This proves \eqref{calc:273h}. The same identity over \(F\) follows
without taking a square root. Extend the ground scalar
\(\mu\) to a character \(\beta\) of \(K^\times\) of the
same height, so \(\beta|_{F^\times}=\mu\). For a monomial
term on \(M\), the extension \(MK/M\) is unramified
quadratic. The label \(\beta_{MK}\) restricts on \(M\)
to \(\mu_M\), so an ordinary centre of \(\mu_M\) is the
trace of the centre of \(\beta_{MK}\). The rank-two
coefficient over \(MK\) is unchanged from \(M\) by
the local unramified lifting theorem. Each phase in
\eqref{calc:273e}--\eqref{calc:273f} over \(MK\) is therefore exactly the ground
phase, since it is linear in that last centre. Hence
\begin{equation}\label{calc:273i}
\fitmath{.86\linewidth}{w_F(BW(R)(\mu-1))=1 .}
\end{equation}
\proofstep{4}{Descending the scalar second difference}\hypertarget{proofstep:5579502}{} 

For \(\eta,\mu\) on \(F\) of heights at most \(q\), put
\(f(\mu)=w_F(B(\mu-1))\). Unramified quadratic induction
applied to \eqref{calc:273b} with a norm pullback gives
\begin{equation*}
\fitmath{.86\linewidth}{f(\mu)^2=\mu(D)^{-2}.}
\end{equation*}
Indeed every constituent of \(B\) has slope \(>q\), so
the unramified sign is unchanged by those scalar twists.
We also claim
\begin{equation}\label{calc:273k}
\fitmath{.86\linewidth}{w_F(B(\eta-1)(\mu-1))=1 .}
\end{equation}
Here a square alone would leave a sign.

To prove it choose \(\beta\) on \(K\) extending \(\mu\)
as above. Compare the second difference on \(K\) at
\(\eta_K,\beta\), equal to one by \eqref{calc:273b}, with that on \(F\)
at \(\eta,\mu\). Consider one monomial term on \(M\)
with centre \(c\). Write \(a\) for the centre of \(\eta_M\),
\(X\) for the centre of \(\beta_{MK}\), and \(p=\Tr X\)
for the centre of \(\mu_M\). The Tate double quotient for
characters \(\eta_M,\mu_M\) is
\begin{equation*}
\fitmath{.987\linewidth}{\lambda\left(\frac{c(c+a+p)}{(c+a)(c+p)}\right)^{-1}
     \eta_M\left(\frac{c+a}{c+a+p}\right)
     \mu_M\left(\frac{c+p}{c+a+p}\right).}
\end{equation*}
The quotient of the expression over \(MK\) by that over
\(M\) is exactly \(H_{\lambda\eta_M}(X,\beta_{MK})/ H_\lambda(X,\beta_{MK})\) from the formal unramified
case of \eqref{calc:273d}, by taking norms in the first two factors.
In particular the discrepancy is given by \eqref{calc:273e} or \eqref{calc:273f}
with \(n=X X^\sigma,\ d=a\).

Extend \(\eta\) to \(\tilde\eta\) on \(K\) at its original
height. We now use \eqref{calc:273b} for the split third difference
on \(K\) at \(\beta,\beta^\sigma,\tilde\eta\).
On each \(MK\) its first two centres have product
\(XX^\sigma\), and the last centre has trace \(a\).
Its inverse thus gives precisely the discrepancy just
calculated, by \eqref{calc:273e}--\eqref{calc:273f}. Their product is one, proving
\eqref{calc:273k}.

Finally
\begin{equation*}
\fitmath{.987\linewidth}{\frac{Q(R\mu)}{Q(R)}
   =\mu(D)^2\,w_F(BW(R)(\mu-1))\,f(\mu)^2
                         w_F(B(\det R-1)(\mu-1))=1}
\end{equation*}
by \eqref{calc:273i}--\eqref{calc:273k}, since \(\Sw\det R\le q\).
This proves \eqref{calc:273a} and the marked signed assertion.

\proofstep{5}{Removing the sign below the next degree}\hypertarget{proofstep:5581819}{} 

Put \(L_0=m-2i\), also for primitive \(T\), where \(L_0=i\).
Write \(b=(u+1)/2\). In the preceding theorem
\begin{equation}\label{calc:273l}
\fitmath{.86\linewidth}{Q(R)=1 \quad\hbox{if}\quad
       u<L_0\quad\hbox{or}\quad
       b\le q,\quad u+b<m-i.}
\end{equation}
This also proves the signed comparison for the nonminimal
tests \(d\le q\) in these cases. In particular \(u=L_0\)
is covered whenever \(b\le q\).

Here are the two lower-degree calculations needed for
\eqref{calc:273d}. With \(s=r_1+r_2,\ j=\max(r_1,r_2)\), one has
\begin{equation}\label{calc:273m}
\fitmath{.86\linewidth}{\begin{array}{ll}
 H_\lambda=\psi(n/c), & s+j<2h,\\
 H_{\lambda'}/H_\lambda=\psi(n((c')^{-1}-c^{-1})),
                                      &s+j<2h+\Delta .
 \end{array}}
\end{equation}
In the second case take the parameters of \eqref{calc:273f}.
Indeed in component \(a=1,2\) the first term of
\(V(c)-1\) is \(\bar X/c\) of order at least
\(h-r_{3-a}\), and \(U(c)-1\) starts with \(n/c^2\).
All errors gain \(h-j\). In taking the differences
each estimate gains \(\Delta\). The resulting component
increments are strictly above \(r_a/2\), the norm
increment strictly above \(h/2\) for \(\lambda\), and
\(U(c')-1\) above \((h-\Delta)/2\) for \(\zeta\).
These statements follow from the displayed bounds
using \(r_a\le j<h\). Thus the additive terms are
\(2n/c\) and \(-n/c\), or their differences as in
\eqref{calc:273f}. All errors have positive order.
In particular \eqref{calc:273d} is one if \(s<h\), or its quotient
is one if \(s<h+\Delta\).

Put \(\mu=\det R\). Extend \(\mu\) to \(\beta\) on \(K\)
of the same height and put \(V=\Ind_{K/F}\beta\).
Induction with \(\delta\) the unramified quadratic gives
\begin{equation*}
\fitmath{.987\linewidth}{w_K(B_K(\beta-1))
       =w_F(B(V-1-\delta))=f(\mu)\,w_F(BW(V)).}
\end{equation*}
Indeed \(\det V=\delta\mu\) and the unramified sign
again cancels. For a monomial term over \(M\) the factor
of \(w_F(BW(V))\) is the formal unramified \eqref{calc:273d}, with
\(X\) a centre of \(\beta_{MK}\). This follows by dividing
the Tate variation over \(MK\) by that over \(M\), taking
norms and using \(\Tr X\) for its centre
over \(M\). The identity includes the case when \(V\)
splits. By \eqref{calc:273b} and \(w_F(B)^2=\kappa_E(-1)\) we have
\(Q(R)=w_F(BW(R))/w_F(BW(V)).\)
For \(u<L_0\), both roots are one by the strict vanishing
in \eqref{calc:273m}. Indeed \(s\le u\), the monomial terms have
height at least \(L_0\) in ground units except for
\eqref{calc:273g}, where \(h+\Delta=L_0\).

Now let \(b\le q,\ u+b<m-i\). For either \(R\) or
the formal \(V\), write \(s=u\) or
\(s=2\Sw\beta\) respectively.
If \(s<L_0\), the corresponding root is already one.
Otherwise take two ground scalar characters of heights
\(b_1=\lceil s/2\rceil,\ b_2=\lfloor s/2\rfloor\)
whose ordinary coefficients have product the ground
norm \(n\) in \eqref{calc:273d}. Both heights are positive in this
range and \(b_1\le b\le q\). We compare with their split
expression. Since \(s+b_1\le u+b<m-i\le2L_0\)
and \(2i+\Delta=m-i\) in \eqref{calc:273g}, \eqref{calc:273m} applies to both
expressions. It suffices to match norms through relative
grade \(s-L_0\) in ground units, with the usual scaling
in a tame cubic.

For the ramified \(P/F\), set \(t=s-L_0\). We have
\(2t<b_2,\ b_1+t<i\) by \(s+b_1<2L_0\) and
\(s+b_1<m-i\). Thus the same low twist argument as in
\eqref{calc:273h} applies over \(F\) at this \(t\), including the
rank-two norm for \(R\). For the formal \(V\) apply
the scalar-centre argument to \(\beta\) over \(PK/K\)
and take the norms from \(K\) to \(F\). This gives the
same multiplier \((c_\kappa/Ns_P)^2\) for the norm.
Over a tame cubic \(J/F\) we have \(s-L_0<s/4\)
by the same strict bounds. In the formal case the
centre over \(K\) is unchanged over \(JK\), so its norm
is unchanged. In the rank-two case first pass to \(K\)
and use the cyclic cubic check of \eqref{calc:273h} over \(JK/K\).
The local unramified lifting theorem keeps the rank-two coefficient unchanged over both \(K/F\) and
\(JK/J\), proving the required congruence over \(J\)
itself. This proves the split comparison on all terms.
The split expression is one by \eqref{calc:273k}. Both roots are
therefore one, proving \eqref{calc:273l}.

\proofstep{6}{Class bijection for \(2u<m\)}\hypertarget{proofstep:5586181}{} 

Consider the twist-minimal even row \(s=2m\), \(m>1\)
odd, with minimum pair Swan \(2m+u\) and \(2u<m\), as
in \eqref{calc:248a}--\eqref{calc:272a}. If \(m>4i\), then
\(u<m/2<m-2i\) and \eqref{calc:269c} applies directly. The other
possibility is \(m<4i\), including every primitive test.
Fix an ordinary presentation of a minimizing test.
Equation \eqref{calc:269b} gives all compact classes once, and the
shallow restriction and multiplicity-space argument
of \eqref{calc:259c} gives all arithmetic classes once. Between
these parametrizations use local rank two with the
unramified sign in \eqref{calc:273a}. For the fixed presentation
\(Q(R)\) is a function of the isomorphism class of \(R\),
and its invariance under unramified quadratic twisting
makes the correction a bijection. The comparisons follow
from \eqref{calc:259b} and \eqref{calc:273a}.

The separation argument of \eqref{calc:269c} again proves independence
of all choices. In particular for a different minimizing
test \eqref{calc:263a} changes the label by a character of height
at most \((u-1)/2\le q\). This is exactly a ground scalar
twist in the second range, so the projective data and the
choice of range are preserved. In the first range \eqref{calc:264b}
preserves the inducing field. The two minimum loci agree
by \eqref{calc:249b}. Thus the inverses agree first on a fixed
minimum locus and then on their union. No assertion on
the remaining even pair phases is needed for this descent.
\end{proof}

\begin{proposition}[The quadratic product at unequal depths]\label{calcs:E3.12}
Keep the hypotheses and notation of \eqref{calc:272a}, but take
an arbitrary supercuspidal test \(\tau'\) of depth
\(b\ne t=m/2\), with parameter \(T'\). Then both
identities of \eqref{calc:272b} hold at this test. In particular,
for \(D_R=\det R=\omega_\rho\),
\begin{equation}\label{calc:274a}
\fitmath{.86\linewidth}{{w_F(Y\otimes(T')^\vee,\psi_F)
   = w_F(\tau_0\times(\tau')^\vee,\psi_F)\,
     w_F(\tau_{D_R}\times(\tau')^\vee,\psi_F).}}
\end{equation}
\end{proposition}
\begin{proof}
Indeed the two quadratic pair Swans are \(4\max(t,b)\),
so \(d=4\max(t,b)-m\ge m>u\) in \eqref{calc:271a}.
Thus the displayed assertion follows from \eqref{calc:272b}.
All Euler factors are one, and the product has the
required Swan \(8\max(t,b)\).

For every \(\Sw_E\lambda\le r\) the first input still
has odd Swan \(m\) since \(r<a\), and its parameter
is \(T_\lambda\) by \eqref{calc:266a}. Thus
Proposition~\ref{calcs:A2.8} gives \(J_N(\lambda)=J(\lambda)\)
individually over \(F\). Indeed if the two scalar-minimal
depths agree, the second scalar height must exceed \(m/2\)
to change the depth. Otherwise the two cores have unequal
depths. This proves both identities of \eqref{calc:272b}, including
the case \(\lambda=D_R\).

We record also the compact variation used below. This
calculation requires only that the first label change
have height \(<a\) and that the full depths differ.
For a test with ramified minimal field use the two
compact formulas in Step~1 of Proposition~\ref{calcs:A2.6}.
Write \((\tau')^\vee=\tau_y\mu\) with \(y\) the coefficient
of its ramified minimal part over a quadratic field \(D\),
and \(C\) an ordinary coefficient of \(\mu\), zero for
height zero. In \(E^\times\) put
\(U=N_{E\otimes_F D/E}(\gamma+C+y).\)
This is the value of the quadratic norm polynomial even
if the algebra splits. The compact unequal-depth formulas
give
\(J_N(\lambda)/J_N(1)=\lambda(U)^{-1}.\)
Indeed, if the scalar height is below the larger minimal
depth, put the scalar on that higher input. The minimal
depths must then differ, and the source character occurs
only at \(U\) in the denominator. Putting the scalar on
the source changes both source characters by the same
norm pullback. If the scalar height exceeds both minimal
depths, put it on the test and use the formula divided
by the square of its standard factor. The same source
endpoint remains and the full middle term is independent
of \(\lambda\). These alternatives exhaust the ramified
case since both minimal depths are half-integral.
See also the endpoint calculation in Lemma~\ref{calcs:C3.17}.

For an unramified inducing field \(F_2/F\), write the
dual test parameter as the induction of \(\xi\). Let \(C_2\)
be its ordinary coefficient over \(F_2\) for the trace
character, zero at height zero. The same compact variation
holds with
\[
 U=N_{EF_2/E}(\gamma+C_2).
\]
Indeed the unramified inducing calculation in Step~2 of
Proposition~\ref{calcs:A2.6} reduces the pair to the standard
twist of the lifted first input by \(\xi\), up to a common
induction constant. The lifted label changes by
\(\lambda\circ N_{EF_2/E}\), since the unramified sign is
the same in both lifts. The ordinary rank-two standard
formula reads this change inversely at \(\gamma+C_2\).
If the inducing algebra splits after base extension,
multiplying the two scalar evaluations gives the same norm.
\end{proof}

\subsection{Equal Swan conductors and unequal depths}

\begin{proposition}[Equal-Swan comparison below the first break]\label{calcs:E3.13}
Suppose \(i>m/4,\ 0<u<i\), with \(i=m/3\) for a
primitive test. These assumptions imply \(2u<m\).
Continue to write \(q=\lfloor m/4\rfloor\), and put
\(D=\det R\) for the ground determinant in \eqref{calc:259c}.
For every test of the same odd Swan \(m\), \eqref{calc:272a}
holds in this range as well.
\end{proposition}
\begin{proof}
Let \(W=T\otimes(T')^\vee\), \(S(T,T')=m+d\), and
write \(J(\nu),J_N(\nu)\) in this paragraph for the
arithmetic and compact pair roots with first input twisted
by the ground character \(\nu\). Every constituent
of \(\Ad^0 T\) has slope at least \(i\).
For an induction these slopes are \(i,(m-i)/2,(m-i)/2\)
by the inducing-field character ratio, and in the
primitive case they are all \(m/3\).
On \(H=W_F^{u+}\) the representation \(T\) remains
irreducible by \eqref{calc:259c}'s argument with \(u<i\).
If \(W^H\ne0\), the Hom line supplies
\begin{equation*}
\fitmath{.987\linewidth}{T'=T\mu^{-1},\qquad W=\mu+\mu\Ad^0T,
                   \qquad d=\Sw_F\mu\le u .}
\end{equation*}
Conversely if \(W^H=0\) the restriction integral in \eqref{calc:249a}
gives \(d>u\), since through index \(u\) the endomorphism
multiplicity is one and the disagreement persists past \(u\).
Thus these two disjoint cases exhaust the tests.

For \(d\le q\) the test has common ordinary coefficient.
Indeed Proposition~\ref{calc:270} would otherwise give \(d\ge a\).
The label in the common group has height \(d\), by the
common-group Tate formula, including tame and unramified
labels when \(d=0\). Equations \eqref{calc:273a}, \eqref{calc:273l} give the
result since \(u<i\le m-2i\). Take henceforth \(d>q\).
In particular \(d>u/2\), and the squared theorem gives
\(J_N(1)^2=J(1)^2\).

We use an \(E\)-character \(\theta\) of height \(d\).
For the common group take the quotient of the first
label by the test label. For the other group take the extension of Proposition~\ref{calcs:E2.9}. Put \(\nu_E=\nu\circ N_{E/F}\).
For \(\Sw\nu\le q\), the compact variation is
\begin{equation}\label{calc:274b}
\fitmath{.86\linewidth}{\frac{J_N(\nu)}{J_N(1)}
   =\nu_E(\gamma)^{-1}
         \frac{w_E(\theta\nu_E,\psi^\circ)}
              {w_E(\theta,\psi^\circ)}.}
\end{equation}
This follows from the common-group formula or \eqref{calc:270e}
since \(\nu\) is trivial on determinants of the ordinary
subgroup. We use the virtual representation
\(\mathcal W(V)=V-1-\det V\).
By \eqref{calc:267a} or \eqref{calc:270b} the quartic compact root divided by
\(J_N(1)J_N(D)\) is
\begin{equation}\label{calc:274c}
\fitmath{.86\linewidth}{w_E(\theta\,\mathcal W(R_E),\psi^\circ).}
\end{equation}
The arithmetic counterpart divided by \(J(1)J(D)\)
is \(w_F(W\mathcal W(R))\), by \eqref{calc:259c} and \eqref{calc:273l}.

\proofstep{1}{The displacement of the label}\hypertarget{proofstep:5594637}{} 

If \(q<d\le u\), the common group applies as \(d<a\).
The character \(\theta\) has the form
\begin{equation}\label{calc:274d}
\fitmath{.86\linewidth}{\theta=(\mu')_E,\qquad
   \Sw_F(\mu'/\mu)\le4d-m<2d-u .}
\end{equation}
To prove this let \(C\) be an ordinary scalar coefficient
of \(\mu^{-1}\), put \(w=\varpi^a C\) and change the
basis to \(1,z+w\) by \(P=1+w e_{12}\).
The twisted coefficient is \(\gamma+C\) on the ordinary
subgroup by the trace and determinant bounds at grade \(a\).
The new companion of \(z+w\) agrees with that of \(z\)
modulo \(\frP_2^{a+1}\). Indeed the linear polynomial
coefficient changes by \(-2w\) and the constant changes by
\(w\Tr z+w^2\). We use
\(2e\ge l\ge i>d,\ 3d<m\), and
\(v_E\Tr z\ge l+1\).
Thus in this basis the group and the ordinary law are
the original ones by \eqref{calc:263a}, with the changed
field label.

For \(x\in U_E^{4d-m+1}\) the commutator
\(P M_x P^{-1}M_x^{-1}-1\) has grade at least
\(m-2d+(4d-m+1)=2d+1\ge a\), since \(P-I\)
has grade \(m-2d\). The term linear in \(P-I\)
has zero trace against \(\gamma\), and the next one
has grade at least \(2(m-2d)+4d-m+1=m+1\).
The determinant of the commutator is one. On these
units the changed label therefore differs from the
original exactly by the norm pullback of \(\mu^{-1}\).
Every character of height \(<i\le l\) over \(E\)
descends with unchanged height as in \eqref{calc:259c}, proving
\eqref{calc:274d}. The strict inequality follows from \(2d+u<m\).

Here is the resulting invariance. For \(V=R\), or
\(V=\Ind_{K/F}\beta\) with \(K/F\)
unramified quadratic and \(\Sw_K\beta\le(u-1)/2\),
\begin{equation}\label{calc:274e}
\fitmath{.86\linewidth}{w_F(\mu'\mathcal W(V))
                       =w_F(\mu\mathcal W(V)).}
\end{equation}
We use \eqref{calc:273d}, including its unramified version in the proof
of \eqref{calc:273l}. If \(b=\Sw(\mu'/\mu)<2d-u\),
the centre of \(\mu\) changes by relative grade at least
\(d-b\), with zero change for a tame quotient. In base
units \(X\) has order at least \(-u/2\). The quotient of
the two arguments of \(\xi\) has increment of order at
least \(d-u/2+d-b>u/2\). The norm increment in \eqref{calc:273d}
has order at least \(2d-u>b\), and its change has order
at least \(2d-u+d-b>d\). Thus both terms are unchanged.
In the unramified version the possible unramified determinant
sign cancels since the twists have unchanged height.

\proofstep{2}{Comparing the two variations}\hypertarget{proofstep:5597157}{} 

Let \(K/F\) be unramified quadratic, and extend \(D\)
to \(\beta\) on \(K^\times\) of the same height.
Put \(V=\Ind_{K/F}\beta\), so
\(\det V=\zeta D\) for the unramified sign \(\zeta\).
Every slope of \(W\) is greater than \((u-1)/2\).
Induction of the varying pair over \(K\) therefore gives
\begin{equation}\label{calc:274f}
\fitmath{.86\linewidth}{\frac{J_K(\beta)}{J_K(1)}
       =\frac{J(D)}{J(1)}\,w_F(W\mathcal W(V)).}
\end{equation}
Here \(J_K\) uses the two restricted parameters, and
the unramified sign cancels because \(W\) and \(WD\)
have the same Swan. The signed quadratic theorem over
\(K\) identifies the left side with the corresponding
compact variation. In the case \(d>u\), \cite[4.6]{DeligneHenniart} kills the correction on the right since all slopes
of \(W\) exceed \(u\). On the compact side the lifted
version of \eqref{calc:274b} gives exactly the ground variation.
Indeed \(\theta\) keeps its ordinary centre under lifting
by the midpoint argument of \eqref{calc:272a}, or directly by norm
pullback for the common group. Since \(2\Sw D<d\),
Tate variation evaluates at that centre and the extended
character restricts to \(D_E\). Thus \eqref{calc:274f} gives equality
of variations. Both \eqref{calc:274c} and its arithmetic counterpart
are one by the same strict slope bound.

Suppose \(q<d\le u\). The two true lifted field labels
in the common group have quotient \(\theta_{EK}\)
by the local unramified norm law. Also
\(\beta_{EK}|_{E^\times}=D_E\), with subscripts denoting
norm pullback. Applying induction to \eqref{calc:274b} over \(EK/E\)
now gives for the compact left side of \eqref{calc:274f}
\begin{equation*}
\fitmath{.987\linewidth}{\frac{J_N(D)}{J_N(1)}\,
          w_E(\theta\mathcal W(V_E)).}
\end{equation*}
Indeed the prefactor at \(\gamma\) descends and
\(\Ind_{EK/E}\beta_{EK}=V_E\).
All dimension-zero, determinant-one corrections are
independent of additive scaling.

For either \(V\) or \(R\), denoted by \(U\) below,
\begin{equation*}
\fitmath{.987\linewidth}{w_E(\theta\mathcal W(U_E))
    =w_F(\mu'\mathcal W(U))
    =w_F(\mu\mathcal W(U))
    =w_F(W\mathcal W(U)).}
\end{equation*}
The first equality follows by induction, since
\(\kappa_E\mu'\) has height \(l>u\), and the last by
the decomposition of \(W\) and the slopes of the adjoint
greater than \(u\). Both use \cite[4.6]{DeligneHenniart},
and the middle equality is \eqref{calc:274e}. Taking \(U=V\)
in \eqref{calc:274f} proves equality of the signed variations.
Taking \(U=R\) proves equality of \eqref{calc:274c} with its
arithmetic counterpart. Together with equality of the
squares at the fixed quadratic test this proves \eqref{calc:272a}
throughout the claimed tensor range. In particular
this includes all primitive minimizing tests with
\(u<m/3\).
\end{proof}

\begin{proposition}[Split comparison at unequal depths]\label{calcs:E3.14}
For the compact data of \eqref{calc:263a} with \(u<m\), put \(\lambda=\omega_\rho\), and let \(\tau_\lambda\) have coefficient \(\gamma\) and label \(\chi_E\lambda\). For every quadratic supercuspidal \(\tau'\) of full depth different from \(m/2\), including scalar-dominant twists,
\begin{equation}\label{calc:275a}
\fitmath{.86\linewidth}{{\gamma_F(\Pi\times\tau'^\vee)
   =\gamma_F(\tau_0\times\tau'^\vee)
      \gamma_F(\tau_\lambda\times\tau'^\vee).
       }}
\end{equation}
Consequently the two-sided signed correspondence, including scalar translates, holds in both ranges \(m>4i,\ u\le m-2i\) and \(m<4i,\ u<i\), as specified in \eqref{calc:275b}.
\end{proposition}
\begin{proof}
The label \(\chi_E\lambda\) is admissible since
\(\Sw_E\lambda\le (u-1)/2<a\). Write \(t\) for the
full depth of \(\tau'\).
The proof compares the two integrals with those of
\(\Sigma=\tau_0\boxplus\tau_\lambda\). In particular it
requires no identification of a quartic field label
with a Weil character. Work first with unitary data. For a unitary source
the auxiliary label \(\chi_E\) can be made unitary by
an unramified change as in \eqref{calc:263a}, adjusting \(\lambda\)
inversely by its square. The product at unequal depths
is unchanged because the two rank-two pairs have equal
conductors.

\proofstep{1}{The two block coordinates}\hypertarget{proofstep:5601726}{} 

Put \(h=\lceil\max(t,m/2)\rceil,\ \Delta=h-a\) and
\(\psi_h(x)=\psi_F(\varpi^{-h}x)\). We use the following
two sets of ideals \(P^i\) in two-by-two matrices and
depths \(l,b\).

\noindent\(\bullet\)\enspace If the larger depth is half-integral and nonintegral,
  take \(P^i=\frP_2^i,\ l=b=h,\ \nu=\varpi\).

\noindent\(\bullet\)\enspace If the larger depth is integral, take
  \(P^i=\varpi^iM_2(\OO_F),\   l=\lceil h/2\rceil,\ b=\lfloor h/2\rfloor+1,\ \nu=1\).

Write \(K_i=1+P^i\) for \(i\ge1\),
\(H=\nu e_{12},\ \kappa(B)=\psi_h(\tr(HB))\).
The two source diagonal blocks use the companion \(Z\)
of \(\varpi^\Delta z\), in the basis \(1,\varpi^\Delta z\).
We use the four vectors
\begin{equation*}
\fitmath{.987\linewidth}{1,\quad \varpi^\Delta z,\quad
  (\varpi^{2\Delta+1}/\nu)Y,\quad
  (\varpi^{3\Delta+1}/\nu)zY}
\end{equation*}
in the true \(E\)-linear realization of \eqref{calc:263a}.
The simple-root weights are \(\psi_h(1,\nu,1)\),
meaning the additive character on the sum with these
three weights. We use \(\psi_h^{-1}\) for the test.

Let \(Z'\) be the test companion at scale \(\varpi^h\),
using its full coefficient before duality. For a depth-zero
core one may take any integral generator with regular
residue before scaling. If \(f_s,f_t\) are the two monic
polynomials, write
\begin{equation*}
\fitmath{.987\linewidth}{(f_s-f_t)(W)/\nu=Q_0+Q_1W,\qquad
  Q=Q_0+Q_1 Z,\quad V=1+Q_1H,\quad Q'=QV,\quad C=Q'-Q.}
\end{equation*}
Then \(Z'=Z+QH,\ Q'=Q_0+Q_1Z'\).
Both \(Q,Q'\) are units of \(P^0\). In the half-integral
chart one scaled norm has valuation one and the other
valuation at least two, and both traces are in \(\pp_F\).
In the integral chart the test is a unit, and the
source has zero norm and trace modulo \(\pp_F\).
In either case \(Q_0\) is a unit and \(Q_1\) integral.
In the even integral chart \(h=2l\) we also allow
\(Q_i\mapsto Q_i+\varpi^l t_i\), with \(t_i\in\OO_F\).
Continue to define \(Q,V,Q',C\) by these new coefficients.
Then \(Z+QH\) agrees with \(Z'\) modulo \(P^l\), which
suffices on \(K_b\), and \(Q'\) still commutes with \(Z'\)
modulo \(P^l\).

We use a test Whittaker function equal to one at the
identity and with right law
\(\psi_h(-\tr(Z'(k-1)))\) on \(K_b\).
Here are details of its existence. For a minimal ramified
core of depth \(a_0-\tfrac12\) or an unramified core of
integral depth \(a_0\), scale its compact second basis vector
by \(\varpi^{h-a_0}\). At depth zero use the finite cuspidal
Whittaker function. Factor \(k\in K_b\) into upper
unipotent times lower triangular. In the half-integral
chart the diagonal increments have valuation
\(\ge\lceil h/2\rceil\) and the transported lower entry
has valuation \(\ge\lfloor h/2\rfloor+h-a_0\).
These reach the ordinary group for the ramified core.
For the unramified core \(a_0<h\), both bounds reach
\(\lfloor a_0/2\rfloor+1\). In the integral chart all
three entries have valuation at least \(b\), sufficient
for either core. The upper factor has the prescribed
generic value, and its product error in the trace vanishes
since \(2b>h\) in the integral chart and the companion
raises the chain by one in the other chart. A scalar
twist with ordinary coefficient \(c_0\) adds
\(\varpi^h c_0\) to the scaled generator and applies
the upper shear by this scalar to the companion basis.
The scalar lies in \(\pp_F\) in the half-integral
chart and in \(\OO_F\) otherwise, so this shear
preserves \(K_b\). On \(K_b\) the determinant twist is
ordinary by the same bounds on the trace and determinant
of the increment. These pointwise values permit probability
projection onto the required right law, keeping the value
at one. For \(h=2l\) in the integral chart project further
onto the right generic law on \(n(\varpi^l\OO_F)\).
This preserves the first law because \(l+b>h\), and
keeps the value one by left equivariance.

\proofstep{2}{Two source vectors with the same local values}\hypertarget{proofstep:5605680}{} 

Start with the vector of \eqref{calc:262a} for \(\Pi\).
For \(\Sigma\) use induction from the lower block
parabolic and an open-cell section on \(n_+(M)\)
equal to a constant tensor of the two quadratic type
vectors on a sufficiently small ball \(M\in P^D\),
zero off the ball. Normalize the open-cell Whittaker
integral to have value one at the identity. Explicitly
it integrates the two quadratic Whittaker functionals
at the section on \(n_+(M)\) against \(\kappa(-M)\).
This is the usual open-cell realization of the Whittaker
functional, also by twisted Jacquet exactness and
uniqueness as in Lemma~\ref{lem:direct-jpss}. Take \(D\) large enough to
kill the character on the ball and to make \(K_D\)
fix both inducing vectors. For block diagonal arguments
in \((P^0)^\times\times(P^0)^\times\), changing variables
in this integral simply gives the product of the two
quadratic Whittaker values. The section is right invariant
under \(n_-(P^0)\). Indeed multiplying \(n_+(M)\) by such
a lower element replaces \(M\) by \((1+MD')^{-1}M\)
and gives diagonal factors in \(K_D\) for \(D'\in P^0\).
The inverse substitution preserves the same support.

On \(\Pi\) the same right lower invariance follows from
\eqref{calc:263b}. Its physical grade is at least \(\delta>m\)
and the repeated ordinary coefficient has zero lower
trace. In the half-integral chart this bound follows from
the chain order \(P^0\), and in the integral chart the
extra \(\varpi\) on the second pair more than compensates
for the possible grade loss in the upper-right entry
of a lower block. On both vectors every
\(\diag(q,q)\) for \(q=Q\) or \(-Q\)
has the same right scalar
\(\chi_E(q)^2\lambda(q)\). This follows from \eqref{calc:263c}
for \(\Pi\) and from the two field labels and invariance
of the ball under conjugation for \(\Sigma\).

On \(\diag(k_1,k_2)\), \(k_i\in K_l\),
the raw values of the two vectors agree. Indeed factor
each \(k_i\) into upper unipotent times lower triangular.
After transporting back to \(1,z\), the lower factors
are in \(1+\frP_2^a\). In the integral chart use
\(2l\ge h\ge a\), and in the half-integral chart use
\(h\ge a\). They give the same ordinary law by \eqref{calc:263b}.
The upper phases are identical. In particular the value
on \(K_b\times K_b\) is the character
\(\psi_h(\tr(Z(k_1+k_2-2))).\)
Project both vectors onto this right law. This preserves
their values on \(K_l\times K_l\). Explicitly for
\(k=UL\) the value divided by its linear trace phase
is \(\psi_h(-\tr(Z(U-1)(L-1)))\).
This is one except possibly at \(h=2l\) in the integral
chart, where it depends only on \(k\bmod K_b\).
The cross term for multiplying by \(K_b\) is invisible.
The lower invariance and the field scalar persist by
normalization.

\proofstep{3}{Translating and locating the two integrals}\hypertarget{proofstep:5608542}{} 

For either projected function \(W\) set
\begin{equation*}
\fitmath{.987\linewidth}{W_Q(g)=\operatorname{avg}_{R\in P^b}
                   \kappa(-R) W(g n_+(Q+R)).}
\end{equation*}
The right laws for \(n_+(R), n_-(D')\) and
\(\diag(k_1,k_2)\), for \(R,D'\in P^b\)
and \(k_i\in K_b\), are respectively
\begin{equation*}
\fitmath{.987\linewidth}{\kappa(R),\qquad \kappa(-QD'Q),\qquad
 \psi_h\tr\big((Z+QH)(k_1-1)+(Z-HQ)(k_2-1)\big).}
\end{equation*}
These are \eqref{calc:267b} and translation in the averaging ball.
The two diagonal traces in the lower calculation cancel
since \(Z\) commutes with \(Q\). All second-order terms
paired with \(Z\) or \(H\) vanish on \(P^{2b}\).

In the direct integral the upper law cuts the last row to
\(e_2^t+e_2^tP^l\). In the dual integral the lower first
row as in Proposition~\ref{calc:270} cuts the last column to \(C+P^l e_{22}\),
where \(P^l e_{22}\) denotes last-column matrices.
Indeed at \(D'=e_1 r\) the two phases pair \(r\) with
the column and with \(\nu Q_1 Q e_1\), respectively.
For \(C'\) on this box the remaining inverse column cut is
\(g^{-1}e_1+(Q')^2 e_1\in P^l e_1 .\)
To verify it put \(p=1+C'D'\). In the product
\(P(g)n_+(C')n_-(D')\) the left upper factor has block
\(D'p^{-1}g^{-1}\), the new right upper argument is
\(p C'\), and the right diagonal is
\(\diag(p,(1+D'C')^{-1})\).
We use \(D'p^{-1}\) as free variable in \(P^b\) before
discarding any errors. In all other terms \(D'\) can
be replaced by this variable and \(C'\) by \(C\) since
\(P^{l+b}\) is invisible against \(Z,H\). The resulting
coefficient of the variable is
\(g^{-1}H+Q'HQ'+[Z,C]=(g^{-1}+(Q')^2)H ,\)
by \(C=Q Q_1H\) and \(Q=Q_0+Q_1 Z\). Trace duality
gives the claimed cut.

The direct row cut writes \(g=n\diag(c,1)k\)
with \(k\in K_l\), and the inverse column cut writes
\(g(-Q'^2)=n\diag(1,c)k\).
The test representation's right upper character on \(K_b\) forces
\(c\), respectively \(c^{-1}\), to be one modulo the
diagonal ideal of \(P^l\). Indeed one can commute this
character through \(k\) by \(l+b\) and through \(Q'^2\)
by the commutation with \(Z'\) at the ordinary precision.
Testing all upper entries of \(P^b\) then gives the
assertion since \(Z'_{21}=1\). Thus the two domains are
contained in \(N_2K_l\) and \(N_2K_l(-Q'^2)^{-1}\).

\proofstep{4}{Comparison without a central Gauss sum}\hypertarget{proofstep:5610932}{} 

At the direct representatives \(g\in K_l\), the translated
source value is \(\kappa(gQ)W(\diag(g,1))\),
the same for both sources. At every remaining dual
argument write \(M=Q+C'+R\). Then \(M\equiv Q'\)
modulo \(P^l\), and the exact elimination is
\begin{equation*}
\fitmath{.987\linewidth}{P(g)n_+(M)=n_+(M^{-1}g^{-1})
       \diag(-M^{-1},g M)\, n_-(M^{-1}).}
\end{equation*}
The lower factor fixes both vectors. Each diagonal
block is congruent to \(-V^{-1}Q^{-1}\) modulo \(P^l\)
when \(g\in K_l(-Q'^2)^{-1}\). Remove the common upper
\(V^{-1}\) on the left and field scalar \(-Q^{-1}\)
on the right. What remains is in \(K_l\times K_l\).
The two source values are therefore identical pointwise,
including the entire middle coefficient if \(h=2l\).

For completeness the direct integral can be made nonzero.
When \(l=b\) its integrand on the sole quotient cell
is \(\kappa(Q)\) by the opposite ordinary laws.
Otherwise divide it by \(\kappa(Q)\) and average over
the two free residue digits \(t_i\) above. The multiplier
at \(g\in K_l\) is
\begin{equation*}
\fitmath{.987\linewidth}{\kappa\big((g-1)\varpi^l(t_0+t_1Z)\big).}
\end{equation*}
Since \(Ze_1=e_2\), this selects the last row of \(g\)
equal to \(e_2^t\) modulo \(P^b\). After upper and \(K_b\)
elimination the representative is \(\diag(c,1)\).
The extra test upper character at level \(l\) forces
\(c\equiv1\bmod\varpi^b\). Hence the average is the
positive volume of the identity cell, and some choice
gives a nonzero direct integral. This uses no assumption
on which middle label occurs in the test.

The source centres coincide by \eqref{calc:263c}, so the transport
from the weighted character to \(\psi_F\) is identical.
The two functional equations now give equality with
the split pair, and multiplicativity gives \eqref{calc:275a}.
Unramified variation removes the normalization. By the
unequal-depth rank-two exponents the pair Swan is
\(8\max(t,m/2)\), and both Euler factors are one.

\proofstep{5}{Unequal-depth support and middle digit}\hypertarget{proofstep:5612992}{} We compare the unequal-depth integrals in \eqref{calc:275a}, \eqref{eq:calculation-121} and Proposition~\ref{calcs:E4.46}. 

The three arguments use the same two cuts and the same middle digit. They depend on the original vector and chart in \eqref{calc:262a}, the actual even field action and, for \eqref{calc:275a}, \eqref{calc:263b}, \eqref{calc:263c}. Only \(b_0=l=a\) of Proposition~\ref{calc:255as} is needed for its first identity. In this proof write \(b\) for the projecting depth in \eqref{calc:275a}, \(h\) for its scale, with \(P^l,P^b\) as there.

1. The only test for a translated quadratic core on \(K_b\) beyond its unipotent and ordinary lower triangular laws is the determinant increment. The determinant of the increment itself has valuation at least \(h\) in the nonintegral chart, greater than the allowed scalar height, and at least \(2b>h\) in the integral chart. The upper shear adding a scalar preserves the period-two ideals in the first chart since its entry is in \(\pp_F\). A field multiplier commuting with \(Z'\) and lying in the unit group of the order preserves the trace projection. For the extra upper projection when \(h=2l\), only a multiplier congruent to one modulo \(\pp_F\) is used. Its conjugation difference on an upper increment of order \(l\) has order \(\ge l+1\), zero linear trace pairing by commutation and product correction of order at least \(2l+1\). This verifies the tested scalar, including a depth-zero core.

2. In the source, for a change of scale \(\Delta=h-a\), the physical orders of the four basis elements in ground units are \(0,\Delta+1/2,2\Delta+1-v_F\nu+\delta/4,3\Delta+3/2-v_F\nu+\delta/4\). The lower off-diagonal block of order zero has physical order at least \(\delta/4\), using the extra upper-right factor of \(\varpi\) within the block if \(\nu=\varpi\). This justifies the trivial lower law in \eqref{calc:275a} for \(u<m\). For arbitrary \(u\), use the full trace on lower triangular increments of block grade \(l\) instead. Every such entry has physical order \(>m/4\). In the half-integral chart an entry of order \(\lfloor h/2\rfloor\) in position 21 gains at least \(1/2\), including at \(\Delta=0\). The ordinary law thus applies. In the induced section the fractional linear change on the small open-cell ball is invertible there in both directions, with diagonal corrections fixing the tensor vector. The field scalars for the split section follow by a change of variables on this same ball.

3. The last row and last column cuts are mutual annihilator calculations for \(\psi_h(\nu\,\cdot)\). For the second dual cut put \(p=1+C'D'\) and keep \(R=D'p^{-1}\) as variable. The exact left upper block is \(Rg^{-1}\), the new upper argument \(pC'\), and the two right diagonal entries \(p,(1+D'C')^{-1}\). No integrality of \(g^{-1}\) is used in dropping products. In the remaining factors one can linearize because \(l+b=h+1\) or \(l+b=2h\) with a coefficient of positive chain grade. With the full ordinary matrix, subtracting the translated lower action gives
\begin{equation*}
\fitmath{.987\linewidth}{g^{-1}H+[Z,C]+Q'HQ'-(A+Q'B)H
             =(g^{-1}-M)H .}
\end{equation*}
Here \(Q'=Q+C,\ C=Q Q_1H,\ H^2=0\), and \(A(Z)H=A(Z')H\), likewise for \(B\). The split expression has \(M=-Q'^2\). Testing the remaining diagonal by upper entries is justified by commutation with \(Z'\) modulo \(P^l\) and by \(Z'_{21}=1\). In the integral middle case the two translated digits test the last row independently because \(e_1,Ze_1\) form a basis. The extra test law then cuts the remaining diagonal to the identity modulo \(K_b\). The averaged direct value after removing the indicated phase is the positive volume of that quotient cell.

4. After insertion of the even field unit \(X\) the two diagonal blocks of \(N_0\) contribute \(\nu(B_1-2Q_1)\) and its middle simple root contributes \(\nu(B_1-Q_1)\). Against the direct phase this gives \(\nu(2B_1-4Q_1)\) in Proposition~\ref{calcs:E4.36}. Against the split source it gives \(2\nu B_1\) in Proposition~\ref{calc:255bc}. For \(h=2l\) both the product of the two remaining increments and the triangular elimination correction depend only on their residues after division by \(\varpi^l\) and the coefficient modulo \(\pp_F\). These residues agree because the rescaled \(A,B\) vanish modulo \(\pp_F\). The changes on \(N_2\backslash\GL_2\) use right translations by units and those on the column are translations, so the ratio has no further measure multiplier. In Proposition~\ref{calcs:E4.36} the column volume is one since the two exponents sum to \(a+1\). Its scale and JPSS sign give the two arguments \(\varpi^{-m}X\) and \(-\varpi^{-2m}M\); in Proposition~\ref{calcs:E4.46} the quotient of centres removes \(\varpi^{2h}/\nu\) exactly. No additional finite sign enters.

\proofstep{6}{Two full signed families in the even row}\hypertarget{proofstep:5617840}{} 

Let \(m>1\) be odd. For a minimizing rank-two parameter
\(T\) write \(i\) for the least inducing break or \(m/3\)
in the primitive case. On the compact side read this from
the local rank-two parameter of the minimizing test.
Then the two-sided correspondence with determinant and
every signed test in ranks one and two holds on the
following classes, including their scalar translates:
\begin{equation}\label{calc:275b}
\fitmath{.86\linewidth}{{\begin{gathered}
  s=2m,\qquad \min S=2m+u,\qquad
   \begin{array}{ll}
     m>4i,&u\le m-2i,\\
     m<4i,&u<i .
   \end{array}
 \end{gathered}}}
\end{equation}
In particular \(4u<m\) is covered for every minimizing
type without any restriction on its projective image.

For the first line combine \eqref{calc:269c}, \eqref{calc:272a}, \eqref{calc:274a} and
\eqref{calc:275a}. For the second use Proposition~\ref{calcs:E3.11} and \eqref{calc:274b}--\eqref{calc:274f}
at equal depth. We check the other depths in the wider
range \(m<4i,\ 2u<m\). The tensor \(W=T\otimes(T')^\vee\)
has the single slope \(\max(m/2,t)>u\). Hence
\begin{equation}\label{calc:275c}
\fitmath{.86\linewidth}{w_F(Y\otimes(T')^\vee)=w_F(W)\,w_F(WD),\qquad D=\det R,}
\end{equation}
by \cite[4.6]{DeligneHenniart}. The correcting unramified
sign disappears at this even pair Swan. On the compact
side \(\tau_{\omega_\rho}=\tau_0 D\) since
\(\omega_\rho=D_E\) and \(\Sw D\le\lfloor m/4\rfloor\).
Both first inputs on the compact side have depth \(m/2\),
since \(\Sw D<m/2\). Apply Proposition~\ref{calcs:A2.8}
to each against the different-depth test, using scalar
compatibility of local rank two for the second. This
identifies the two factors in \eqref{calc:275c} with those
in \eqref{calc:275a}.

Finally a scalar twist relating two minimizing representatives
has height \(<m/2\). It carries the locus of minimizing tests
to its translate, leaves the projective test unchanged
and preserves both displayed conditions. The least inducing
break in the first line is unchanged on changing a minimizing
test by \eqref{calc:264b}, since the character ratio still has height
\(m-2i>i\). Indeed on the units of height \(m-2i\) the
original ratio is nontrivial and the label change is trivial.
Consequently the smallest adjoint slope remains \(i\)
since the other two adjoint slopes are \((m-i)/2>i\),
by induction of the ratio of height \(m-2i\).
Any quadratic inducing
field gives a character constituent of the adjoint, so
no smaller inducing break is possible.
In the second line the minimizing tests differ by ground
characters as in Proposition~\ref{calcs:E3.11}. Transfer of a scalar twist to
the tests, compact local converse and the proved bijection
on minimal classes therefore give the same correspondence
on the entire orbits. Local multiplicativity supplies
the nonsupercuspidal generic tests.
\end{proof}

\begin{lemma}[A threshold for equal-depth comparison]\label{calcs:E3.15}
Keep \(m<4i,\ 2u<m\) in Proposition~\ref{calcs:E3.11}. Write
\(h=(m-i)/2\), including \(h=i\) for primitive \(T\),
and define
\begin{equation*}
\fitmath{.987\linewidth}{D_T(x)=x+(x-i)_++2(x-h)_+,\qquad
    d=S(T,T')-m,\qquad y_+=\max(0,y).}
\end{equation*}
If \(d>D_T(u)\), then
\begin{equation}\label{calc:276a}
\fitmath{.86\linewidth}{\gamma_F(\Pi\times(\tau')^\vee)
          =\gamma_F(Y\otimes(T')^\vee).}
\end{equation}
For \(i\le u<h\) the threshold is \(2u-i\).
For \(h\le u<m/2\) it is \(4u-m\). In particular
the disjoint leading residues always match, and every
different ordinary coefficient matches when \(4u<m+a\)
with \(a=(m+1)/2\).
\end{lemma}
\begin{proof}
Indeed the positive slopes of the adjoint of \(T\) are
\(i,h,h\) as in the proof of Proposition~\ref{calcs:E3.13}, so
\begin{equation*}
\fitmath{.987\linewidth}{D_T(x)=\int_0^x\!\dim\End_{W_F^v}(T)\,dv.}
\end{equation*}
At each positive upper group the restrictions of
\(T,T'\) are isomorphic or have no common constituent,
by the equal-rank case of the argument of \eqref{calc:249a}.
Thus the excess \(d\) is exactly \(D_T\) at the last
index where they disagree, taking zero for agreement
on wild inertia. Consequently \(d>D_T(u)\) is equivalent
to every slope of \(W=T\otimes(T')^\vee\) being greater
than \(u\). This proof also works for different depths.

For equal depth the unramified sign in \eqref{calc:273a} is invisible
since \(d>u\) gives even pair Swan. The strict slope
condition makes both arithmetic corrections in \eqref{calc:274c},
\eqref{calc:274f} trivial. The compact ones are trivial by \(d>u\),
using \eqref{calc:270e} outside the common group and the common
Tate variation inside. Explicitly the signed pair ratio
for \(D=\det R\) descends as in \eqref{calc:274f} because the
midpoint of the height-\(d\) character lifts by \eqref{calc:272a},
and \(2\Sw D\le u-1<d\). The product
therefore agrees by the squared theorem. This proves
\eqref{calc:276a} without requiring \(u<i\).

In this tensor interval the remaining signed tests are restricted to
\begin{equation*}
\fitmath{.86\linewidth}{(u+1)/2\le d\le D_T(u),\qquad i\le u<m/2.}
\end{equation*}
For \(d\le\lfloor m/4\rfloor\) within this interval the
ratio is already the single sign of \eqref{calc:273a}, which \eqref{calc:273l}
removes in its stated range. For \(d<i\) the Hom-line
argument in the proof of Proposition~\ref{calcs:E3.13}
still forces a scalar twist, since the last disagreement
is at \(D_T^{-1}(d)=d<i\).
For \(i<d<m-2i\) in the induced case this index is
\(x=(d+i)/2\), strictly between \(i\) and \(h\).
On \(W_F^{x+}\subset W_P\) the inducing lines remain
distinct since \(2x-i=d<m-2i\). The common restriction
of \(T,T'\) there has these two lines, each with stabilizer
\(W_P\). Hence \(T'\) is induced from the same field. The endpoints
\(d=i,m-2i\) should retain their own inertia calculation.
At \(d>m-2i\) the single highest region of the adjoint
has already ended and \(W\) is isoclinic of slope
\((m+d)/4\). Indeed its restrictions past the last
disagreement are then trivial and it has no invariants
at that index.
\end{proof}

\section{Projective breaks and the shallow tensor interval}\label{sec:group-E3.16}\runningguide{Part \thepart\quad\S\thesection\qquad Projective breaks and the shallow tensor interval}

\subsection{The first break and simultaneous norm transfer}

\begin{proposition}[Comparison at the first projective break]\label{calcs:E3.16}
The full two-sided signed correspondence in the second range of \eqref{calc:275b}, including determinant preservation and scalar covariance, extends to
\begin{equation}\label{calc:277a}
\fitmath{.86\linewidth}{m<4i,\qquad u\le i.}
\end{equation}
\end{proposition}
\begin{proof}
It remains to treat the odd integer \(u=i\). Then
\(3i\le m<4i\), and \(i\le l\) where \(l\) is the
break of the approximating field \(E\). Put
\(q=\lfloor m/4\rfloor\). We use \eqref{calc:275c} and \eqref{calc:276a}
to restrict to equal-depth tests with \(d\le i\).
Only \(d=i\) will require a new last-digit argument.

For \(d\le q\), Proposition~\ref{calcs:E3.11} covers the minimizing tests.
If a nonminimizing one occurs then \((i+1)/2\le q\),
and \eqref{calc:273l} gives \(Q(R)=1\). Indeed \(i<m-2i\)
or \(m=3i,\ i+(i+1)/2<2i\), with the exceptional
value \(i=1,\ m=3\) having no such test.

Suppose \(q<d<i\). Now \(T'=T\mu^{-1}\) by \eqref{calc:276a},
and the proof of \eqref{calc:274d}--\eqref{calc:274f} applies with one
modification. The bound \(2d+u<m\) is still strict.
For \(V\) in \eqref{calc:274f} the strict stability assertions
remain valid since its slopes are at most \((i-1)/2\).
For \(R\) one must compare the additional factors
\begin{equation*}
\fitmath{.987\linewidth}{w_F(\kappa_E\mu'\mathcal W(R)),\qquad
    w_F((\Ad^0T)\mu\mathcal W(R)).}
\end{equation*}
They are independent of \(\mu',\mu\) of height \(<i\).
Indeed higher slopes contribute one. At slope \(i\)
use the monomial description of \eqref{calc:273a}, with an unramified
or tame inducing extension in the adjoint at \(m=3i\).
For induction at \(m=3i\) the projective wild image has
sole break \(i\) and the inducing character ratio of
height \(i\) on \(P\) may instead be handled over \(P\)
itself. The rank-two restriction to \(P\) retains slope
\(i/2\) by the shallow quotient in \eqref{calc:259a}. On each field
\eqref{calc:273m} at \(s=h\) evaluates the correction by the norm
divided by the leading scalar coefficient. Twists below
that height leave its residue unchanged. The quotient of
the two additional factors is \(w_F(B\mathcal W(R))\)
with \(B\) of \eqref{calc:273a}. It is one by the proof of \eqref{calc:273l}:
in the strict range it vanishes by \eqref{calc:273m}, and at \(m=3i\)
the split comparison applies since \(q<d<i\) implies
\(i>1,\ (i+1)/2\le q\). This proves the assertion for
these tests as well.

\proofstep{1}{The last ramification group at \(d=i\)}\hypertarget{proofstep:5626646}{} Assume that \(d=i\). 

Put \(W=T\otimes(T')^\vee,\ H=W_F^{i+},\ N=W_F^i\),
and \(Z_0=W^H\). The last disagreement is \(i\) by
\eqref{calc:276a}, so \(W^N=0\). All slopes outside \(Z_0\) exceed
\(i\). On \(N\), \(T\) is irreducible. For an induction
the two lines are distinct on \(N\cap W_P\) since their
ratio has height \(m-2i\ge i\), and \(N\) exchanges them.
For a primitive input the whole noncyclic wild projective
image occurs. Thus each character of \(N/H\) occurs
at most once in \(Z_0\), by applying Schur's lemma to
the twisted Hom space. The group \(N/H\) is abelian in
the common finite quotient, so these are distinct lines.
There are two when \(3i<m\), four when \(3i=m\),
by the endomorphism multiplicity just past \(i\).

Each orbit of lines gives induction of a character from
an unramified extension. To see this, wild inertia
centralizes the last graded group, so the stabilizer of
a line first gives a tame extension of ramification index
\(e_0\). The character has height \(e_0 i\) there.
Its digit on \(N\) is fixed by inertia. Indeed pass to
a finite tame Galois closure of the inducing field.
The restricted character on the closure has height
\(e_1 i\), where \(e_1\) is the total tame index.
Inertia acts trivially on this unit grade, since its
action on a uniformizer modulo the next grade has order
dividing \(e_1\), and \(i\) is integral. The absolute
group \(N\) is the corresponding upper group over that
closure. Reciprocity on the last unit grade gives the
claim. Multiplicity one therefore fixes each line under
inertia.

Write \(\Psi(x)=(-1)^{\Tr_{k/\mathbf F_2}(b x)}\)
for the residue character, \(b\ne0\), and use its trace
pullbacks. Let \(c_1,\dots,c_n\) be the leading digits
of these lines, including all Frobenius conjugates, in the
coordinate \(1+\varpi^i t\). Thus their values are
specified by \(\Psi(\Tr(c_j t))\) over
the respective residue extensions. Write
\begin{equation*}
\fitmath{.987\linewidth}{r_z=\overline{N_{E/F}z/\varpi},\qquad
 \theta(1+z^i t)=\Psi(c_\theta\bar t).}
\end{equation*}
Here the common group applies since \(d=i<a\), and
\(\theta\) has height \(i\). We prove
\begin{equation}\label{calc:277b}
\fitmath{.86\linewidth}{{\sum_j c_j^{-1}
                        =\frac{r_z^i}{b c_\theta^2} .}}
\end{equation}
\proofstep{2}{Recovering a reciprocal sum by tame variations}\hypertarget{proofstep:5629009}{} 

We use the unramified extension of degree four, with residue
field \(k_4\), so that the two true quadratic types retain
their coefficients and their common label quotient is the
norm pullback by the local lifting theorem. The signed
rank-two pair theorem over this field applies. For
\(x\in k_4\), twist the first input by a scalar \(\nu_x\)
of top digit \(x\) on grade \(i\), taking the trivial
character at zero. Write \(\Psi_4\) for the residue
character with parameter \(b\) over \(k_4\).

On the compact side use \eqref{calc:274d}'s change of basis with
\(C\) of order \(-i\), \(\overline{\varpi^i C}=x\).
The comparison of companion polynomials still holds:
the terms \(-2w,w\Tr z,w^2\) have quadratic
orders at least \(2a-i,2a-i+1,4(a-i)\) respectively,
sufficient since \(3i\le m\). On the digit \(1+z^i t\)
the multiplicative commutator is in ordinary grade
\(m-i\ge a\); its linear term has zero trace and
its quadratic term has grade \(2m-3i\ge m\).
As \(P-I=w e_{12}\) has square zero, this term is
\(-(P-I)(M_{z^i t})(P-I)M_{1+z^i t}^{-1}\).
In grade \(m\) replace the last factor by one.
It changes the digit by \(B_0 x^2\) for a fixed
\(B_0\) (zero when \(3i<m\)), since the residue
of \(t\) is a ground residue over the unramified base.
The norm pullback of \(\nu_x\) contributes
\begin{equation*}
\fitmath{.987\linewidth}{\Psi_4\big(x(A_0\bar t+r_z^i\bar t^2)\big),
              \qquad
       A_0=\overline{\Tr_{E/F}(z^i)/\varpi^i},}
\end{equation*}
in multiplicative character notation. The trace term
is integral at this scale since \(l\ge i\).
The changed quotient thus has digit \(c_\theta+L(x)\)
where
\(L(x)^2=A_0^2x^2+B_0^2x^4+xr_z^i/b .\)
This uses the adjoint of squaring for the absolute trace,
and all higher unit grades are trivial. In particular
the term linear in \(x\) is independent of the shear
and the trace coefficient.

Compare the response to a further tame ground twist
for this pair and the pair at \(x=0\). At any \(x\)
where both leading expressions are nonzero the arithmetic
ratio of the twisting classes is
\(\prod_j(1+x/c_j)\). Indeed the higher slopes are
unchanged under tame variation of the ratio by
\cite[4.9]{DeligneHenniart}, since \(i+0\) is strictly smaller
than each such slope. On \(Z_0\) this is just the
ordinary Tate answer and the unramified residue norm,
including the splitting of Frobenius orbits under base
change. On the compact side the common-group formula
gives \((1+L(x)/c_\theta)^2\): the fixed additive
scaling cancels and the ramified quadratic residue norm
squares. Equality of the tame responses identifies these
elements of \(k_4^\times\). Both polynomials have degree
at most four, and omitting their zeros discards at most
eight elements of \(|k_4|\ge16\). Hence they agree as
polynomials. Their linear coefficients give \eqref{calc:277b}.
The single unramified extension used here is dictated by
the degree and the available local lifting formula.

\proofstep{3}{Normalization and the endpoint sign}\hypertarget{proofstep:5632016}{} 

Let \(n_F\) be the residue of \(\varpi^i\) times the
norm of an ordinary quadratic coefficient for \(R\)
at \(\psi_F\). Let \(n_E=\overline{z^i N_{L/E}G}\)
for \(R_E\) at \(\psi_E^\circ\), which has residue
character \(\Psi\). Then
\begin{equation}\label{calc:277c}
\fitmath{.86\linewidth}{n_E^2=n_F r_z^i/b^2 .}
\end{equation}
We include the normalization to cover arbitrary \(\psi_F\).
Write \(s_0=z/f'(z)\) and take \(C_\kappa\) ordinary
for \(\kappa_E\) at \(\psi_F\). As in \eqref{calc:273h} at precision
zero, varying by all tame twists gives
\begin{equation*}
\fitmath{.987\linewidth}{N_{E/F}(N_{L/E}G)\equiv
       N(X_R)\,(C_\kappa/N_{E/F}s_0)^2\pmod{U_F^1}}
\end{equation*}
in multiplicative notation, with \(X_R\) the ground
coefficient. Indeed the induction of the variation
uses \(R\) and \(R\kappa_E\), and on the latter 4.9
with \(i/2+0<l\) gives the square of the variation
against \(\kappa_E\).

To compute the unit in parentheses put
\(a_l=\overline{\Tr(z^l)/\varpi^l}\).
The norm on grade \(l\) has residue map
\(t\mapsto a_l t+r_z^l t^2\), annihilated by the
digit \(x_\kappa=\overline{\varpi^l C_\kappa}\).
Trace duality gives \(b x_\kappa a_l^2=r_z^l\).
Also
\begin{equation*}
\fitmath{.987\linewidth}{a_l^2=r_z^l/\overline{\varpi^l N_{E/F}s_0}.}
\end{equation*}
For odd \(l\), write \(z^\sigma=z-f'(z)\). In
\(\Tr(z^l)\) the surviving term in
quadratic grade \(2l\) is \(l z^{l-1} f'(z)\)
up to sign, since \(l<2e\). For \(l=2e\) it is
\(2z^l\), and \(f'(z)\) has leading term \(2z\).
Squaring gives the stated identity in both cases,
using \(N f'(z)=-f'(z)^2\). Thus the unit in
parentheses reduces to \(1/b\), proving \eqref{calc:277c}.

Return to the two corrections in \eqref{calc:274c}. On the
arithmetic side only \(Z_0\) contributes. The unramified
restriction law keeps the coefficient norm, and \eqref{calc:273m}
at equality gives
\begin{equation*}
\fitmath{.987\linewidth}{w_F(W\mathcal W(R))
      =\Psi\!\left(n_F\sum_j c_j^{-1}\right)
      =\Psi(n_E/c_\theta)
      =w_E(\theta\mathcal W(R_E),\psi_E^\circ).}
\end{equation*}
The middle equality follows from \eqref{calc:277b}--\eqref{calc:277c} by
squaring inside the absolute trace. The last equality
uses the same upper scalar calculation at equality.
All corrections involving \(V\) in \eqref{calc:274f} are one by
strict stability since \(2\Sw\det R<i\).
Thus the signed variations descend as in the comparison
of \eqref{calc:274b} and \eqref{calc:274f}, and equality of the squares at the fixed test
finishes this even pair Swan. This proves \eqref{calc:277a}.
\end{proof}

\begin{proposition}[The sign and the tests below the first break]\label{calcs:E3.17}
Keep \(m<4i,\ 2u<m,\ q=\lfloor m/4\rfloor\), and assume
\begin{equation}\label{calc:278a}
\fitmath{.86\linewidth}{(u+1)/2\le q .}
\end{equation}
Then \(Q(R)=1\) in \eqref{calc:273a}, and every test with
\(S(T,T')=m+d,\ d<i\) has the correct signed factor.
Condition \eqref{calc:278a} omits only \(m=4q+3,\ u=2q+1\), where
there are no nonminimum tests at \(d\le q\).
\end{proposition}
\begin{proof}
We give a simultaneous comparison for the two virtual inputs
\begin{equation}\label{calc:278b}
\fitmath{.86\linewidth}{C=A-\kappa_E,\qquad
 C'=\mu(1+A)-\mu'(1+\kappa_E),\qquad A=\Ad^0T .}
\end{equation}
In the second take \(q<d<i\).
By the Hom argument following \eqref{calc:276a} at \(d<i\) we have
\(T'=T\mu^{-1}\), with \(\Sw\mu=d\).
Indeed \(T\) stays irreducible on \(W_F^{d+}\) and absence
of a Hom line would give excess strictly greater than \(d\).
In \eqref{calc:274d} the conjugation proof uses \(d<i,\ 3d<m\)
and gives \(\theta=\mu'_E\),
\(\Sw(\mu'/\mu)\le4d-m\) without the hypothesis
\(u<i\). We do not use the final strict inequality of \eqref{calc:274d}.

Write \(B\) for either input. Over the unramified extension
\(k/F\) of degree four, for all scalar characters of heights
at most \(q\),
\begin{equation}\label{calc:278c}
\fitmath{.86\linewidth}{w_k(B_k(\beta_1-1)(\beta_2-1))=1 .}
\end{equation}
For \(C\) this is \eqref{calc:273b} over the larger field. For \(C'\)
use \eqref{calc:274b} there. The ordinary character \(\gamma\)
is unchanged, and the two field labels in the
common group have quotient \(\theta_{Ek}\) by the local
unramified lifting theorem in degrees two and four.
The signed quadratic theorem applies over \(k\), a
quadratic extension of a dyadic field. Subtracting the
induced character leaves an affine scalar twist law
by induction, proving \eqref{calc:278c}. The same argument works
over the unramified quadratic \(K/F\).

We prove
\begin{equation}\label{calc:278d}
\fitmath{.86\linewidth}{w_F(B\mathcal W(U))=1,\qquad
          U=R\ \text{or}\ U=\Ind_{K/F}\beta,
             \quad \Sw_K\beta\le q .}
\end{equation}
Here \(\mathcal W(U)=U-1-\det U\). For \(C\) the quotient
formula in the proof of \eqref{calc:273l} gives \(Q(R)=1\) from \eqref{calc:278d},
hence all tests \(d\le q\) by \eqref{calc:273a}. For \(C'\) use \eqref{calc:274f}
and its compact unramified induction identity with
\(D=\det R,\ \beta|_{F^\times}=D\). All slopes of
\(T(T')^\vee\) exceed \(q\). The squared comparison at
the fixed test holds, and \eqref{calc:278d} for the induction
identifies the variations, while \eqref{calc:278d} for \(R\) identifies
the remaining corrections \eqref{calc:274c} by induction from \(E\).
This proves the asserted signed comparison.

\proofstep{1}{A normalized scalar variation}\hypertarget{proofstep:5637493}{} 

Set \(L=m-2i\ge m/3\). For \(U\) as in \eqref{calc:278d} use its
quadratic coefficient \(X\), trace \(p\), norm \(n\),
label \(\xi\), and slope \(r\le q\). In the unramified
induction take the ordinary scalar centre of \(\beta\)
as \(X\), and \(\xi=\beta\). We also use split parameters
with both scalar heights \(r\le q\), taking the split
coefficient and label. A tame input in these latter
two cases contributes one by \eqref{calc:273d}. Thus take \(r>0\).
The two components have order \(-r\) in base units.
All formulas below use additive conductor ideal \(\pp\).
For \(v(x)\ge L-2r\) and a scalar \(\eta\) ordinary at \(x\), put
\(M_U(x)=\eta(n)\,w(U\eta)/w(U).\)
One may choose the trivial character for positive order
and a tame one at order zero. With \(z=x/n\), \(v(z)\ge L\),
the lower scalar formula gives
\begin{equation}\label{calc:278e}
\fitmath{.86\linewidth}{\begin{aligned}
 M_U(nz)&=\psi(2nz-npz^2)\,\xi(1+\bar Xz)^{-1},\\
 M_U(x+y)&=M_U(x)M_U(y)\,\psi(-pxy/n).
 \end{aligned}}
\end{equation}
Indeed the extra scalar argument \(1+pz+nz^2\) is
ordinary since \(L-r>(2r-L)/2\); the discarded exponent
\(n^2z^3\) has positive order by \(4r<3L\). The same
formula follows from Tate over the unramified quadratic
or twice on the split algebra. For the second identity
the mixed increment is ordinary at order \(2(L-r)>r/2\),
and its trace contribution is \(npzz'\) up to positive
order since \(4r<3L\). This proves independence of the
choice of \(\eta\) at a fixed \(x\), and the ordinary
low-twist formula gives \(M_U(x)=1\) for
\(v(x)>-r/2\). In taking sums or traces, one can keep
the common upper height \(t=\max(0,2r-L)\) and the
ordinary law on grades \(>t/2\), even when a leading
digit cancels. Indeed the scalar law on the rank-two
ordinary subgroup and the discarded terms above use
only this upper bound. These identities hold with all orders
scaled by the ramification degree in a tame extension.

\proofstep{2}{Evaluating the twisted constituent}\hypertarget{proofstep:5639468}{} 

Write \(H_\lambda=w(\lambda\mathcal W(U))\) as in \eqref{calc:273d}.
For a character of centre \(c\), height \(h\ge L\), put
\(z=1/c\). Then
\begin{equation}\label{calc:278f}
\fitmath{.86\linewidth}{H_\lambda
       =\psi(nz-npz^2)/M_U(nz).}
\end{equation}
We also need a difference for height \(r<h\le i\).
Take \(\lambda'=\lambda\zeta\),
\(\Sw\zeta\le h-\Delta,\quad \Delta=m-3h>0\), and centres \(c'=c+c_\zeta\).
With \(z'=1/c',\ Z=z'-z\), one has
\begin{equation}\label{calc:278g}
\fitmath{.86\linewidth}{H_{\lambda'}/H_\lambda
           =\psi(nZ-npZz')/M_U(nZ).}
\end{equation}
Here \(v(Z)\ge h+\Delta\ge L\).
If the difference is tame, take unchanged centres.

For verification put \(V_z=(1+pz)/(1+Xz)\) and
\(U_z=1+nz^2/(1+pz)\). In \eqref{calc:278f},
\(V_z=(1+\bar Xz)/U_z\). The argument \(U_z\) is
ordinary for the determinant and for \(\lambda\).
Their combined linear phase is \(nz\), which is
subtracted from \eqref{calc:278e}'s numerator. In \eqref{calc:278g} use
\(V_{z'}/V_z=1+\bar X Z/((1+Xz')(1+pz)).\)
After removing \(1+\bar X Z\) the leading correction
is \(-\bar X Z(X z'+p z)\), ordinary of order at least
\(2(h-r)+\Delta>r/2\), giving phase
\(-npZ(z'+2z)\). The error gains \(h-r\) and is
invisible by \(4r<3h+\Delta=m\).
The argument \(U_{z'}/U_z\) has order of its increment
at least \(2(h-r)+\Delta>h/2\), and \(U_{z'}-1\)
has order at least \(2(h-r)>(h-\Delta)/2\).
Thus the two inverse scalar factors give
\(-nZ+np((z')^2-z^2)\) by the same bound. Combining
with \eqref{calc:278e} gives \eqref{calc:278g}, since
\(Z^2+Z(z'+2z)-((z')^2-z^2)=Zz'\).

These formulas cover the ground terms of \eqref{calc:278b}. Indeed
\(\mu/\mu'\) gives the height-\(d\) difference, and
if \(3i<m\), \eqref{calc:273g} gives the height-\(i\) difference
for \(\kappa_P\mu,\kappa_E\mu'\), also without both
twists in \(C\). The individual terms at \(3i=m\)
have height at least \(L\). In each case the contribution
has the form
\begin{equation}\label{calc:278h}
\fitmath{.86\linewidth}{\psi(nZ-npY)/M_U(nZ),
             \qquad v(Z)\ge L,\quad v(Y)\ge m-i .}
\end{equation}
The coefficients depend only on the constituent.
We next verify \eqref{calc:278h} for the induced terms.

\proofstep{3}{The ramified quadratic term}\hypertarget{proofstep:5641706}{} 

For induced \(T\) use the single character over \(P\)
of height \(L\) in the adjoint, with its scalar twist
when present. We use the raw trace character scaled by
\(s_P\) of order \(-i\). Put \(c=c_{\kappa_P}\),
\(D_0=c/Ns_P\), a unit. For \(v_Py>-i/2\),
\begin{equation}\label{calc:278i}
\fitmath{.86\linewidth}{\psi_P^\circ(y)=\psi_F(D_0^{-1}Ny).}
\end{equation}
Indeed set \(x=-s_Py/c\), of order \(>i/2\).
The ordinary law of \(\kappa_P\) at
\(N(1+x)=1+\Tr x+Nx\) gives this identity.
It follows in particular that a scalar character on \(P\)
ordinary at \(y\) of height \(t<i/2\) descends with
centre \(D_0^{-1}Ny\). On the ordinary grades the norm
term dominates the trace, which has order \(>t\),
and \eqref{calc:278i} applies after multiplying \(y\) by the increment.

Let \(z\) be the reciprocal of the height-\(L\) centre
over \(P\), and put \(Z=D_0 Nz,\ t=2r-L\). For \(t<0\)
\eqref{calc:278f} is one and so is \eqref{calc:278h} with \(Y=Z^2-Z/c\).
Otherwise \(t<i/2\). For the restricted norm write
\begin{equation*}
\fitmath{.987\linewidth}{N n_P=nD_0^2 A_0,\qquad
            v(A_0-1)\ge\min(r/2,i-r).}
\end{equation*}
In fact the low norm comparison of \eqref{calc:273h} works at
every integer height strictly less than
\(\min(r/2,i-r)\). For a split pair apply its scalar
version twice. For the unramified induction apply its
scalar version over \(PK/K\) and take norms.

We use \(\eta_P\) centred at \(y=n_Pz\), descending to
\(\eta\) at \(x=D_0^{-1}Ny=nZA_0\).
The following identity is exact:
\begin{equation}\label{calc:278j}
\fitmath{.86\linewidth}{M_{U_P}(y)=M_U(x)\,
            \eta\big(A_0/(1+p/c)\big).}
\end{equation}
Indeed induce the twisting quotient to \(F\).
The extra factor from \(\kappa_P U\), before the
additive scaling, is
\(\eta(c(c+p))^{-1}\).
For this use the proof of \eqref{calc:273e} with heights \(r,r,t\)
at \(h=i\); it needs \(3r+t<3i\), which follows
from \(5r<m+i\). Its cubic exponent is trivial because
\(2i-2r-t=m-4r>0\). The two Tate factors use
\(t<i/2\). The additive scaling contributes
\(\eta(Ns_P)^2\), giving \eqref{calc:278j}.

Write \(g=\min(r/2,i-r)\). Then \(2g>t\),
\(g>2t-r\), and \(i-r\ge g\), using \(4r<m\).
So \(M_U(x)=M_U(nZ)\) by \eqref{calc:278e} and the extra factor in
\eqref{calc:278j} reads additively as
\(\psi_F(nZ(A_0-1-p/c))\). The first term of \eqref{calc:278f}
over \(P\) has phase \(x\) by \eqref{calc:278i}. The term with
\(p_P\) has phase \(pnZ^2\) over \(F\). Indeed use
the determinant at \(1+n_Pz^2\) of increment order
\(2L-2r>r/2\). In its norm to \(F\) the trace term
is above \(r\) since \(2L+i>4r\); the norm term
gives \(pnZ^2 A_0\), and \(2L-3r+g>0\).
The determinant of a split or unramified input is
ordinary there at the trace of its coefficient as well.
This proves \eqref{calc:278h} with \(Y=Z^2-Z/c\).

\proofstep{4}{The tame cubic term}\hypertarget{proofstep:5644560}{} 

For primitive \(T\) the adjoint is monomial on a tame
cubic \(J/F\), as in \eqref{calc:273a}. Here \(L=i=m/3\).
We use trace characters and measure orders in ground units.
For \(M=J,K,JK\) we can use the ground \(n,p\) in
\eqref{calc:278f} over \(M\), provided the normalized variation there
is taken with ground \(n\), namely
\begin{equation*}
\fitmath{.987\linewidth}{\widehat M_M(y)=\eta_M^*(n)\,
               w_M(U_M\eta_M^*)/w_M(U_M)}
\end{equation*}
with \(\eta_M^*\) any character centred at \(y\).
Indeed \(v(n_M/n-1)>r/2\) by the tame cyclic norm argument
of \eqref{calc:273h}, passing to \(JK/K\) and using actual
unramified lifts on \(K/F,JK/J\). In the split and
unramified cases the scalar centres themselves transfer
by tame norm expansion. Also \(v(p_M-p)\ge-r/2\)
by the ordinary determinant law above half the height.
For the odd rank-two input this uses the ordinary
matrix subgroup on ground scalars. Thus
\(\psi_M(n_Mp_M z^2)=\psi_M(npz^2)\)
since \(2L>5r/2\). The change from \(n_Mz\) to \(nz\)
inside \(M_{U_M}\) is invisible by \eqref{calc:278e}, since
\(3r/2-L<r/2\) and \(5r/2<2L\).
The change of normalization \(\eta_M^*(n/n_M)\)
at \(nz\) gives precisely \(\psi_M((n-n_M)z)\).
This proves the assertion, including the polarization
of \(\widehat M_M\) in \eqref{calc:278e} with \(p/n\).

For \(v(y)\ge L-2r\) one has
\begin{equation}\label{calc:278k}
\fitmath{.86\linewidth}{\widehat M_J(y)=M_U(\Tr_{J/F}y)\,
                 \psi_F((p/n)e_{2,J/F}(y)),}
\end{equation}
where \(e_2\) is the second elementary symmetric function
of the conjugates. First take a cyclic cubic over \(K\).
Multiply the three conjugate variations using \eqref{calc:278e}.
The product character is the norm lift of the restriction
to the base, with centre the trace of \(y\).
By induction and 4.9 against the tame permutation minus
three, its variation is the cube of the base variation
since \(2r-L<r\). The polar terms give precisely
the indicated \(e_2\) on taking the trace to the base.
The cube can be removed since the first formula of
\eqref{calc:278e} and the change of normalization give two-primary
values.

The analogous trace formula holds for an unramified
quadratic step. Indeed the compact coefficient is unchanged
and the lifted label on principal units is its norm
pullback. For split or unramified induction this is
also the direct scalar formula, with the two conjugate
labels when the induction splits. In comparing \eqref{calc:278e}
at \(y\) above with its trace below, the norm of
\(1+y/X\) has the additional term \(Ny/X^2\).
The inverse label contributes \(-pNy/n\) in the phase,
since the increment of order \(2(L-r)\) is ordinary and
the denominator error has order at least \(3L-4r>0\).
The additive quadratic term contributes \(2pNy/n\).
The normalization at ground \(n\) is compatible with
restriction of the character. This proves the asserted
quadratic trace formula also on \(JK/J\).
For noncyclic \(J/F\) choose a lift of \(y\) under
\(\Tr_{JK/J}\) of the same order.
Compare the two paths through \(K\) and \(J\);
the two expressions for \(e_{2,JK/F}\) agree by grouping
its conjugates along either tower. This proves \eqref{calc:278k}
without any sign ambiguity.

Consequently \eqref{calc:278f} over \(J\) takes the form \eqref{calc:278h} with
\begin{equation*}
\fitmath{.987\linewidth}{Z=\Tr_{J/F}z,\qquad
       Y=\Tr_{J/F}(z^2)+e_{2,J/F}(z).}
\end{equation*}
This completes the calculation of every constituent.

\proofstep{5}{Extracting the coefficients with scalar tests}\hypertarget{proofstep:5648102}{} 

By \eqref{calc:278e} the product of two expressions \eqref{calc:278h} has the same form, where
the \(Z\)'s add and the \(Y\)'s add with the additional
cross term \(Z_1 Z_2\). The inverse likewise has the
same form. Thus there is a single pair \(Z,Y\) in
\(F\) with orders at least \(L,m-i\), independent of
\(U\), such that
\begin{equation}\label{calc:278l}
\fitmath{.86\linewidth}{w_F(B\mathcal W(U))
                   =\psi_F(nZ-npY)/M_U(nZ).}
\end{equation}
The same \(Z,Y\) work over the unramified \(k\) of
degree four. All centres, scalar differences and
normalized scalings may be taken unchanged; the
ramified quadratic and the tame cubic stay fields,
and the indicated traces and norms commute with this
base change. We now use only scalar tests over \(k\).

First \(v(Z)>3q/2\). Put \(s=\lfloor3q/2\rfloor\).
If \(s<L\) this is automatic. Otherwise choose two
scalar centres of heights \(b_1=\lceil s/2\rceil,\ b_2=\lfloor s/2\rfloor\), both positive. Their product \(n\) runs
over the full shell of order \(-s\). We have
\(s+b_1<m-i\le2L\), so \eqref{calc:273m} on the split expression
reduces each contribution to its linear term. For \eqref{calc:278g}
this is \(\psi(nZ)\), since \(s+b_1<m-i\le m-h\).
For the tame cubic simply take the trace. For the
ramified quadratic, precision \(t=s-L\) has
\(2t<b_2,\ b_1+t<i\). The two scalar norm comparisons
in \eqref{calc:273h} give \(N n_P\equiv nD_0^2\bmod U^{t+1}\).
Equation \eqref{calc:278i} therefore gives \(\psi(nD_0 Nz)\).
Thus the combined value is \(\psi_k(nZ)\).
It is one by \eqref{calc:278c}. Differences of units span the
integer ring, giving \(v(Z)>s\), as desired.

Now take both split heights equal to \(q\), with
arbitrary centres \(x,y\) of order \(-q\) (the case
\(q=0\) is empty under \eqref{calc:278a}). Then \(M_U(xy Z)=1\)
by \(v(Z)>3q/2\). Equation \eqref{calc:278c} yields
\(\psi_k(xyZ-(x^2 y+xy^2)Y)=1 .\)
Multiply \(x,y\) by arbitrary nonzero Teichm\"uller units
\(a,b\) respectively. Each phase argument is killed
after multiplication by two. Indeed \(e>q/2\)
and \(v(Z)>3q/2\), while \(3q-(m-i)<e\)
since \(m-i\ge2m/3\) and \(2e\ge i\).
Therefore the three additive characters of the residue
variable have the forms
\begin{equation*}
\fitmath{.987\linewidth}{(-1)^{\Tr(\alpha ab)},\qquad
          (-1)^{\Tr(\beta a^2b)},\qquad
          (-1)^{\Tr(\gamma ab^2)}}
\end{equation*}
for residue coefficients depending on the fixed \(x,y\).
Their product is one for every \(a,b\). Trace duality
in \(a\) gives
\(\alpha b+(\beta b)^{1/2}+\gamma b^2=0\).
The three exponents are distinct below the residue
cardinality, which is at least sixteen. Hence all
three coefficients vanish. Taking \(a=b=1\) for every
original \(x,y\) and using differences of units again
gives
\(v(Z)>2q,\qquad v(Y)>3q .\)
Finally \(r\le q\) in \eqref{calc:278d}, so \eqref{calc:278l} is one in all
cases. This proves \eqref{calc:278d} and the signed assertion.

\proofstep{6}{The endpoint \(d=L\)}\hypertarget{proofstep:5651132}{} 

The same assertion under \eqref{calc:278a} includes every test with
\(d=L=m-2i\) when \(i\) is integral, including \(m=3i\).
We use \(B=W-\Ind_{E/F}\theta\) in place of
\(C'\). Since \(L<a\), \eqref{calc:278c} follows by the same
common-group argument and the reduction by \eqref{calc:274f}
is unchanged. For the negative induced term apply the
ramified transfer \eqref{calc:278i}--\eqref{calc:278j} to \(E\), replacing the
break \(i\) there by \(l\ge i\), keeping the original
\(L\). The inequalities only improve, since the scalar
centre now has height \(l\), and \(v(Y)\ge 2L\) or
\(v(Y)\ge L+l\) as required.

When \(3i<m\), write
\(W=\Ind_{P/F}(\chi(T'|_{W_P})^\vee)\).
The rank-two factor on \(P\) is a sum of characters of
height \(L\) or induction of such a character from the
unramified quadratic, by the last group argument of \eqref{calc:271a}
at this endpoint. Indeed for this rank-two factor
\(V_0\) the Swan is \(2L\) and
\(V_0^\sigma=V_0(\chi^\sigma/\chi)\) with translating
character of height \(L\). The two heights in the
split case must both be \(L\). In the irreducible
case a wild lift of \(\sigma\) centralizes the last
positive group in the common finite quotient as in
\eqref{calc:271a}, using \(L>i\). Translation by the nonzero last
digit then forces two distinct lines. Inertia preserves
both, giving the required unramified induction.
We use \eqref{calc:278f} over that unramified extension of \(P\) and
the quadratic trace formula in \eqref{calc:278k} to obtain
\begin{equation*}
\fitmath{.987\linewidth}{\psi_P^\circ(n_P Z_0-n_Pp_PY_0)/M_{U_P}(n_P Z_0),
   \qquad
   Z_0=\Tr z,\quad
   Y_0=\Tr(z^2)+e_2(z).}
\end{equation*}
Now \eqref{calc:278i}--\eqref{calc:278j} applies with \(z\) replaced by \(Z_0\)
and \(z^2\) in the determinant term by \(Y_0\).
It gives \(Z=D_0 N Z_0,\ Y=D_0^2 N Y_0-Z/c\).
Here \(v_P Z_0\ge L,\ v_PY_0\ge2L\).
If \(Z_0\) has higher order, use the same upper bounds
on the scalar heights. When the unramified pair splits
after extension, first multiply both expressions over
the ramified base before applying \eqref{calc:278i}--\eqref{calc:278j}; this
retains the same \(Z_0,Y_0\) and hence the same
ground coefficients.

When \(3i=m\), all of \(W\) is a sum of monomial terms
from unramified extensions of degrees at most four,
by the line argument of \eqref{calc:277a}, which used only \(d=i\)
for this assertion. Apply \eqref{calc:278f} and the trace formula
\eqref{calc:278k} for each such extension, iterating the quadratic
one for degree four. The resulting \(Z\)'s are traces,
and the \(Y\)'s are sums of squares plus \(e_2\).
These descriptions commute with unramified scalar extension
even when an orbit splits, by the multiplication law
in \eqref{calc:278l} (the cross terms have the indicated plus sign).
For the first test in the extraction of \eqref{calc:278l}
the two scalar heights need not coincide. Over an
unramified orbit the linear term in \eqref{calc:273m}
uses the trace of the reciprocal centre since the two
scalar coefficients lift unchanged. In the term above
\(P\) this gives \(n_P Z_0\) before ramified transfer.
The two scalar norm congruences through \(s-L\)
therefore give the same \(nD_0 N Z_0\) in the ground
phase by \eqref{calc:278i}, even if the leading terms of
\(Z_0\) cancel. This proves the first bound on \(Z\).
The equal-height extraction in \eqref{calc:278l} now applies unchanged.
\end{proof}

\begin{lemma}[Simultaneous norm transfer]\label{calcs:E3.18}
Let \(T\) be induced from \(P\) of least break \(i\),
\(3i<m<4i,\ i<u<m/2\), and put
\begin{equation*}
\fitmath{.987\linewidth}{L_0=m-2i=i+\Delta,\quad q=\lfloor m/4\rfloor,\quad
   b=(u+1)/2,\qquad d=S(T,T')-m .}
\end{equation*}
For the correspondence of Proposition~\ref{calcs:E3.11} the signed comparison holds
for every test of Swan \(m\) satisfying either
\begin{equation}\label{calc:279a}
\fitmath{.86\linewidth}{i<d\le L_0,\quad u+b<2d,
          \qquad\text{or}\qquad d>\max(u,2u-L_0).}
\end{equation}
\end{lemma}
\begin{proof}
In the first interval the two approximating fields can
differ. We transfer a quotient of norms between them,
which avoids the stronger precision hypotheses of separate
transfers to \(F\).

Use \(W,J,J_N,\mathcal W\) as in the proof of
Proposition~\ref{calcs:E3.13}. Write
\(Z=\chi(T'|_{W_P})^\vee\), so \(W=\Ind_{P/F} Z\).
The slope argument of \eqref{calc:271a} uses only \(L_0\ge i\).
Thus \(Z\) has Swan \(L_0+d\), and for \(d>L_0\) all
its slopes are \((L_0+d)/2\). For \(d<L_0\) it splits
into characters of heights \(d,L_0\). At \(d=L_0\)
it is split or induced from a character over the
unramified quadratic extension of \(P\), of height \(L_0\),
by the last-group argument of \eqref{calc:271a}.
In particular when \(d>\max(u,2u-L_0)\) its slopes
strictly exceed \(u\). Since \(u/2<i\), restriction to
\(P\) preserves the slopes of \(R\) and of \(V\) in \eqref{calc:274f}.
Consequently the corrections on the arithmetic side of
\eqref{calc:274c}, \eqref{calc:274f} are one by induction and \cite[4.6]{DeligneHenniart} over \(P\). On the compact side \(d>u\) suffices
as in \eqref{calc:276a}, proving the second assertion.

Now take \(i<d\le L_0\). Then \(d<a\), so the common
quadratic group gives \(\theta\) as in \eqref{calc:274b}.
The test \(T'\) is dihedral. Indeed if \(Z\) splits
this follows from the restriction to \(P\). Otherwise
it splits on the compositum of \(P\) with the unramified
quadratic field, and the two distinct lines of the
restriction of \(T'\) there are permuted by \(W_F\).
The stabilizer of either is quadratic. Thus the signed
dihedral theorem identifies \(J\) and \(J_N\), including
the ground twists in \eqref{calc:274b}. It suffices to show
\begin{equation}\label{calc:279b}
\fitmath{.86\linewidth}{w_F\big((W-\Ind_{E/F}\theta)\mathcal W(R)\big)=1.}
\end{equation}
Here the additive scaling disappears in dimension zero with
trivial determinant. If \(d>u\) all the corrections are one
over their inducing fields. Take \(d\le u\) and
\(t=u-d\ge0\). The bound \(u+b<2d\) gives \(2t<b-1\).
By \eqref{calc:273g}, \(E\) has break \(i\) and
\(\kappa_P/\kappa_E\) has height at most \(i-\Delta\).

\proofstep{1}{A split identity over the unramified quadratic}\hypertarget{proofstep:5656782}{} 

Work over \(k=K\), the unramified quadratic extension of \(F\).
For \(M=P,E\) write \(M_k=Mk\), using normalized additive
characters obtained by trace from the corresponding ones
on \(M\). The two characters of \(Z_{P_k}\) have heights
\(d,L_0\). Choose ordinary centres \(c_1,c_2\) for them,
and \(c_3\) for \(\theta_{E_k}\), the norm pullback.
For ground characters \(\beta_1,\beta_2\) on \(k\)
of heights \(b,b-1\) with pullbacks of these same heights
on \(P_k,E_k\), let \(x_{j,M}\) be centres of the pullbacks
and put \(p_M=x_{1,M}x_{2,M}\). Then
\begin{equation}\label{calc:279c}
\fitmath{.86\linewidth}{\psi_{P_k}\big(p_P(c_1^{-1}+c_2^{-1})\big)
                     =\psi_{E_k}(p_E/c_3).}
\end{equation}
Here \(\psi_{M_k}\) denotes the normalized character.
Indeed the signed quadratic pair theorem over \(k\)
and \eqref{calc:274b} give trivial second difference at these twists
for \(W_k-\Ind_{E_k/k}\theta_{E_k}\)
if \(b\le q\). If \(b=q+1\), then \(m=4q+3\), and
the conjugation in \eqref{calc:273c} changes the first label by
\((\beta_1)_{E_k}\delta\), with \(\delta\) of height
at most one. This conjugation argument only needs
\(2e\ge i\ge q+1\), including \(b=i\). The same \(\delta\)
occurs on further twisting by \(\beta_2\).
Since \(d>b\), the height of
\(\theta_{E_k}(\beta_1)_{E_k}\) is \(d\), and a further
twist by \((\beta_2)_{E_k}\) changes its ordinary centre
only by a factor in \(U_{E_k}^{d-q}\subset U_{E_k}^2\).
Tate variation at \(\delta\) therefore cancels in the
second difference. This proves the same assertion here.
The split version of \eqref{calc:273m} now evaluates this second
difference by \eqref{calc:279c}, since \(u+b<2d\).
The inequality \(d>b\) follows from \(u+b<2d\) for \(u>1\).

\proofstep{2}{Transferring the quotient}\hypertarget{proofstep:5658584}{} 

Write \(n_M\) for the norm of the odd quadratic
coefficient of \(R_M\) for the normalized additive character.
The unramified lift keeps \(n_M\). We claim that
\begin{equation}\label{calc:279d}
\fitmath{.86\linewidth}{N_{P_k/k}(p_P/n_P)
             \equiv N_{E_k/k}(p_E/n_E)
                              \pmod{U_k^{t+1}}.}
\end{equation}
Test by all characters \(\nu\) of \(k\) of height at most \(t\).
The ordinary scalar variation on \(R_{M_k}\) reads
\(\nu_{M_k}(n_M)^{-1}\), and that on each pulled-back
character reads \(\nu_{M_k}(x_{j,M})^{-1}\) since
\(2t<b-1\). On dividing, additive normalizations cancel.
By induction the assertion is equivalent to
\begin{equation*}
\fitmath{.987\linewidth}{w_k\big((\kappa_{P_k}-\kappa_{E_k})
                  (R_k-\beta_1-\beta_2)(\nu-1)\big)=1 .}
\end{equation*}
Decompose \(R_k-\beta_1-\beta_2\) into \(\mathcal W(R_k)\)
and the signed scalar differences
\((\det R_k-1)-(\beta_1-1)-(\beta_2-1)\).
For the first term \eqref{calc:273f} applies at height \(i\)
with gain \(\Delta\), since
\begin{equation*}
\fitmath{.987\linewidth}{u+t+u/2<3i+\Delta=m,\qquad
   u+t<2i+\Delta=m-i .}
\end{equation*}
Indeed \(2u<m,\ t=u-d,\ u/2<i<d\).
The second bound kills the resulting difference of inverse
squares. For a scalar difference of height \(b'\le b<i\),
or \(b'<i=b\), use the simultaneous split formula \eqref{calc:273m}.
Its bounds are
\(2b+t<2i+\Delta,\qquad b+t<i+\Delta .\)
The first follows from \(2u+1-d\le m-d\), the second from
\(b+t<d\le L_0\). They also suffice when \(b'<t\).
The possible value \(b'=i=b\) occurs only when
\(m=4i-1\), so \(\kappa_{P_k}/\kappa_{E_k}\) has height
at most one. Both \(\kappa_{M_k}\beta_1\) have height \(i\)
by the pullback hypothesis. Variation by \(\nu\) on the
two characters therefore agrees by 4.9, since \(1+t<i\).
The same applies to the untwisted \(\kappa_{M_k}\).
This proves \eqref{calc:279d}.

Choose \(x\in\OO_k^\times\) of trace one to \(F\).
We can prescribe \(p_P=x n_P\) modulo relative grade \(t+1\).
When \(b<i\) choose any \(\beta_1\) of height \(b\).
When \(b=i\) choose its leading digit different from
zero and that of \(\kappa_{P_k}\), which is also the
digit of \(\kappa_{E_k}\). This is possible over \(k\).
The pullback has height \(i\) on both fields by the
norm map on the break grade, whose annihilator is
the discriminant digit. Now prescribe the centre of
the second character on \(P_k\) to be \(x n_P/x_{1,P}\).
This has order \(-(b-1)\), and the character descends
to \(k\) by \(b-1<i\). Its ordinary centre has the required
precision since \(2t<b-1\). By \eqref{calc:279d} and
\(N_{M_k/k}x=x^2\) on both fields, \(p_E/n_E\equiv x\)
modulo relative grade \(t+1\). Indeed the norm detects
all grades through \(t<i\) by \eqref{calc:273h}.

In \eqref{calc:279c} we may therefore substitute \(x n_M\) for
\(p_M\) on both sides. The coefficient
\(c_1^{-1}+c_2^{-1}\) is defined over \(P\) by choosing
the centres by unramified lifting in the split case and
conjugately in the induced case. Likewise \(c_3\) can
be chosen over \(E\). The trace of \(x\) is one, so
\eqref{calc:279c} gives the corresponding identity over the ground
fields, with the sum interpreted as a trace in the
unramified inducing case. Finally \eqref{calc:273m} with the
actual \(R_M\) evaluates \eqref{calc:279b} by precisely these phases.
This proves \eqref{calc:279a} without a square-root ambiguity.
\end{proof}

\subsection{Comparison above the second break}

\begin{lemma}[The upper comparison after restriction]\label{calcs:E3.19}
Assume \(m<4i,\ i<u<m/2\), and put \(L_0=m-2i\),
also for a primitive test. The signed comparison holds for
\begin{equation}\label{eq:calculation-92}\equationalias{calc:280a}
\fitmath{.86\linewidth}{{d>u,\qquad d\ge 2u-L_0.}}
\end{equation}
Thus the upper condition includes equality when \(u>L_0\).
It also applies when the minimizing test is primitive.
\end{lemma}
\begin{proof}
For different depths the comparison of \eqref{calc:275c}
with \eqref{calc:275a} already applies throughout \(2u<m\).
Hence take \(\Sw T'=m\). In particular both quadratic
inputs have odd Swan and are irreducible on wild inertia.
Set \(W=T\otimes(T')^\vee\).
Since \(d>u\), on the compact side \eqref{calc:274c} is one and
the variation in \eqref{calc:274f} descends by the strict Tate bound
as in \eqref{calc:276a}. On the arithmetic side it suffices to prove
\begin{equation}\label{calc:280b}
\fitmath{.86\linewidth}{w_F(W\mathcal W(U))=1}
\end{equation}
for \(U=R\) and for the unramified induction \(V\) in
\eqref{calc:274f}. Every slope of \(W\) exceeds \(u/2\) by \eqref{calc:276a},
since \(D_T(u/2)=u/2\). We can test \eqref{calc:280b} after a
tame cubic extension if needed. Induction in virtual
dimension zero and \cite[4.9]{DeligneHenniart} applied to
\(\mathcal W(U)\) and the tame permutation minus three
against \(W\) give the cube of the ground answer.
By \cite[4.2]{DeligneHenniart} it has two-power order since \(\mathcal W(U)\)
has dimension zero and trivial determinant. This is
the descent used in \eqref{calc:170a}, and needs no normality.

For primitive \(T\) take a tame cubic on which \(T\)
becomes induced, as in \eqref{calc:259a}. All slopes and Swans scale
by its ramification index \(e_0\). The inducing break
is \(e_0m/3\) by the single projective break. The
restriction of \(T'\) remains irreducible since the
tame extension leaves wild inertia unchanged. Thus after scaling and renaming
we have \(T=\Ind_{P/F}\chi\) and \(3i\le m\).
Here \(U\) has slopes at most \(u/2<i\). The calculation
of \eqref{calc:279a} gives
\begin{equation*}
\fitmath{.987\linewidth}{W=\Ind_{P/F}Z,\quad
 Z=\chi(T'|_{W_P})^\vee,\qquad
 \Sw_P Z=L_0+d .}
\end{equation*}
For \(d<L_0\) its slopes are \(d,L_0\), and for
\(d\ge L_0\) they are both \((L_0+d)/2\), also by the
conjugation argument when \(L_0=i\). Hence if
\(d>2u-L_0\), all slopes exceed \(u\); restriction of
\(U\) to \(P\) retains its slopes. This proves \eqref{calc:280b}
by induction and 4.6.

\proofstep{1}{Equality by a second quadratic restriction}\hypertarget{proofstep:5664321}{} 

Now \(d=2u-L_0>u\), so \(u>L_0\ge i\) and \(Z\)
has the integral slope \(u\). Its last action is scalar.
Indeed in a common finite quotient for \(Z\) and its
conjugate over \(P\), the last positive group over \(P\)
is central in ground wild inertia, as in \eqref{calc:271a}.
A wild lift of the nontrivial element of
\(\Gal(P/F)\) preserves the last characters
of \(Z\), because \(Z^\sigma=Z(\chi^\sigma/\chi)\)
and the translating height \(L_0\) is strictly smaller.
If there were two distinct eigenspaces they would
therefore both be stable under ground wild inertia
in \(T'\), contrary to wild irreducibility. Equivalently,
on the common last group the two eigenspaces for \(Z\)
are those for \((T')^\vee\) after removal of the same
scalar \(\chi\); the conjugation law for \(Z\) uses
the actual intertwiner on \(T'\).

If \(Z\) splits, its two height-\(u\) characters have
identical leading digit. Their products against
\(\mathcal W(R_P)\) in \eqref{calc:280b} give identical signs by
\eqref{calc:273m}, so cancel. For \(V_P\) the smaller slope bound
is strict. If \(Z\) is irreducible
and induced from the unramified quadratic over \(P\),
the two last digits over that extension coincide by
the same scalar assertion. The digit of the inducing
character is therefore fixed by residue Frobenius.
Apply \eqref{calc:273m} over the unramified quadratic. The coefficient
norm of \(R_P\) lifts unchanged by the local unramified
law, so the phase is evaluated on a ground digit and is
one by the residue trace of degree two. Again \(V_P\)
uses strict stability. These alternatives exhaust the
cases with reducible wild restriction, by the odd order
of tame inertia and Clifford theory.

In the remaining case \(Z\) is irreducible on wild inertia.
Cancel its integral last scalar by a character as in
Proposition~\ref{calcs:E1.2} and minimize. Its twist-minimal odd Swan \(b_0\)
is strictly less than \(2u\). After a further tame cubic
extension if necessary, it is induced from a ramified
quadratic of least break \(j\le b_0/3<u\), with the same
notation after scaling all indices. Restore the scalar
twist in this induction. The full inducing character
has height \(2u-j\), whereas the slopes of the restriction
of \(U_P\) to that quadratic field are at most
\(\max(u/2,u-j)<(2u-j)/2 .\)
Here the two terms are the branches of the quadratic
Herbrand function, and both inequalities use \(0<j<u\).
Induction and 4.6 now give one. Descend the tame cubic
as above, with \(Z\) in place of \(W\). This proves
\eqref{calc:280b} and \eqref{calc:280a}.
\end{proof}

\begin{lemma}[Comparison above the second adjoint break]\label{calcs:E3.20}
Under the assumptions of \eqref{calc:279a}, the signed comparison
also holds when
\begin{equation}\label{calc:281a}
\fitmath{.86\linewidth}{{\qquad
     d>L_0,\qquad d>u\quad\text{or}\quad d+L_0>u+b .
      \qquad}}
\end{equation}
Here \(d>L_0\) is imposed in both alternatives.
Together with \eqref{calc:279a} this includes all \(d>u\)
for induced \(T\) with \(3i<m<4i\).
\end{lemma}
\begin{proof}
By \eqref{calc:279a} it suffices to treat \(L_0<d\le2u-L_0<2i\).
The compact test field has break \(i\).
Indeed this is \eqref{calc:273g} for the common coefficient.
Otherwise the uniformizer polynomials of Proposition~\ref{calc:270} differ
by \(\varpi Q\) with \(v_E Q=m-d>L_0\), so the change
of the linear coefficient has quadratic order at least
\(m-d+1>i+1\). The derivative formula of \eqref{calc:259a} gives
the same break. The projective break or least inducing
break of \(T'\) is at most this by \eqref{calc:259a}, hence is
strictly below \(m/3\). Thus \(T'\) is induced, and
its least inducing break is \(i\) by the last assertion
of \eqref{calc:134b}. In particular the signed dihedral comparison
identifies the ground factors and their variations in \eqref{calc:274b}. Here the equality of compact
and least inducing breaks for \(m>3i'\) and another
least break \(i'\) uses \eqref{calc:259d} when \(m>4i'\) and
the trace estimate of \eqref{calc:134b} otherwise. The preliminary
inequality \(i'\le i<m/3\) keeps it in this strict range.
It is enough to prove \eqref{calc:279b} with the actual \(\theta\)
there or its extension in Proposition~\ref{calcs:E2.9}.

The representation \(Z=\chi(T'|_{W_P})^\vee\) has both
slopes
\(s=(d+L_0)/2>L_0,\qquad s\le u.\)
Its determinant has height at most \(L_0\). In fact
\(\det Z=(\chi/\chi^\sigma)(\det T/\det T')_P .\)
In the common group the ground determinant ratio has
height at most \(\lfloor d/2\rfloor\) by restriction.
Outside that group the same bound follows on
\(U_F^{\lfloor d/2\rfloor+1}\) by the two ordinary
laws. The scalar increment has quadratic grade \(>d\ge a\),
and the difference of the two ordinary matrices has
grade \(-d\) by Proposition~\ref{calcs:E2.9}. Since \(d<2i\), restriction to
\(P\) preserves this bound on the height.

Let \(X\) be the full ordinary coefficient of \(Z\)
at a normalized additive character on \(P\). For a split
pair take the two scalar centres, for an unramified
induction the inducing centre, and for an odd minimal
type with a possible higher scalar twist use its compact
coefficient plus the scalar centre. We use the notation
\begin{equation}\label{calc:281b}
\fitmath{.86\linewidth}{C_Z=\tr(X^{-1})
           =\tr(X)/\det X,\qquad v_P C_Z\ge d .}
\end{equation}
Indeed \(\tr X\) is ordinary for \(\det Z\)
above \(s/2\), by the central restriction of the ordinary
law or the scalar trace formula. Since \(s/2<i<L_0\)
and \(v_P(\det X)=-2s\), the assertion follows.
These choices can be kept under unramified restriction,
using both conjugate centres if the inducing field splits.

\proofstep{1}{The high quadratic formula in rank two}\hypertarget{proofstep:5670043}{} 

We recall the input in the precise dimensions used here.
If \(A\) is an odd quadratic parameter of slope \(D\)
and coefficient norm \(n_A\), and \(Z\) has rank two
and both slopes \(s>3D/2\), then
\begin{equation}\label{calc:281c}
\fitmath{.86\linewidth}{w_P(Z\mathcal W(A))=\psi_P(n_A C_Z).}
\end{equation}
This is the rank-two instance of the argument in the proof of
Lemma~\ref{calcs:D1.4}, with \(\psi_P\) normalized. To specify the
dependencies, \eqref{calc:273m} gives its high scalar profile \(n_A\).
In the tame Sylow reduction there, the coefficient of
the restricted \(A\) agrees with the ground \(n_A\)
to relative precision \(>D/2\) in ground units by the
same scalar profile argument. More explicitly its class
through \(D/2\) is fixed by conjugacy in the unramified
closure, using the ordinary norm variations at heights
\(\le D/2\) with the usual tame scaling. Its trace mean
has the ground high scalar profile by induction against
the tame permutation minus its degree. Their difference
is invisible at \(s>3D/2\).

Over the tame field use scaled \(s,D\). For a quadratic
induction of least break \(j\le D\) of the high input,
the inducing height \(2s-j\) exceeds \(3(2D-j)/2\).
The local high scalar result for the restriction of \(A\)
and the quadratic restriction bound in that section
replace its raw coefficient by the norm over the base.
Indeed the error of grade at least \(-3D-j\) divided
by the raw inducing centre of grade \(-2s\) has grade
\(>-j\), killed by the raw trace character. For \(j>D\)
use \(j\le 2s/3\) and strict stability as there.
The split and unramified cases use high scalar variation
and unramified covariance. The substitution of the compact
reciprocal for the sum of reciprocal centres there costs
grade at least \(4s/3>2D\), also after tame scaling.
Descent uses 4.9 against the tame permutation minus its
degree and 4.2 for the two-primary phase, exactly as
in that section. All the restriction estimates there
include rank two. Thus this use of \eqref{calc:281c} needs no
higher-rank correspondence.

For a split \(A=\beta_1+\beta_2\) with scalar heights
\(b,b-1\), centres \(x_1,x_2\), the analogous identity
with \(n_A=x_1x_2\) holds provided \(2s>u+b\).
We give a direct check to include \(2s=3b\).
For a scalar \(\beta\) of height \(\le b<s\) and centre
\(x\) the standard variation is
\begin{equation*}
\fitmath{.987\linewidth}{\frac{w_P(Z\beta)}{w_P(Z)}
   =\psi_P(2x)\,\Lambda_X(1+x/X)^{-1}
                          \beta(N(X+x))^{-1}.}
\end{equation*}
For an odd minimal coefficient this is \eqref{calc:258a}.
For a split or unramified pair use the two Tate quotients
or the quotient over the unramified field. For a higher
scalar twist use the upper formula of \eqref{calc:258a} twice, with
scalar centres \(C,C+x\), and cancel the two Tate
quotients at \(C\). Here \(\Lambda_X\) is the field label including the higher scalar norm twist.
The middle terms are retained by the displaced Tate
quotient of \eqref{calc:273d}.

In the second difference the inverse field character
is evaluated on
\begin{equation*}
\fitmath{.987\linewidth}{1-\frac{x_1x_2}{(X+x_1)(X+x_2)},}
\end{equation*}
and \(\beta_j\) on \(N((X+x_j)/(X+x_1+x_2))\).
The three increments are ordinary, since
\(2s-u>s/2\) and \(s-b>(b-1)/2,\ s-b+1>b/2\).
The higher scalar norm error in the field label
is likewise invisible by \(2(2s-u)>s\).
All terms beyond the leading ones have positive
grade in the phase by \(2s>u+b\).
The three linear phases are respectively
\(x_1x_2 C_Z,-x_1x_2 C_Z,-x_1x_2 C_Z\).
Negating the second difference gives the claimed
formula for \(\mathcal W(\beta_1+\beta_2)\).

\proofstep{2}{Quadratic stability across the depth ranges}\hypertarget{proofstep:5673759}{} 

If \(d>u\), then \(2s=d+L_0>3u/2\) because
\(L_0>u/2\). Equation \eqref{calc:281c} applied to \(A=R_P\)
and \eqref{calc:281b} give \(w_F(W\mathcal W(R))=1\), as required
by the strict scalar stability at \(\theta\).

If \(d\le u\), assume \(d+L_0>u+b\).
Again \(2s>3u/2\), and \(u+b<2d\), so
\(2t<b-1\) for \(t=u-d\). The common group applies.
Repeat \eqref{calc:279c} with \(C_Z\) in place of
\(c_1^{-1}+c_2^{-1}\), now using the split formula
just proved over \(P_k\). The argument of \eqref{calc:279d}
is unchanged since \(b+t<L_0\) and
\(2b+t<2i+\Delta\). We use the same trace-one choice
and simultaneous norm transfer. The bound \eqref{calc:281b}
allows the substitution of \(x n_P\) into this phase
at the available precision \(t+1\).
After tracing down, \eqref{calc:281c} over \(P\) and \eqref{calc:273m} over
\(E\) prove \eqref{calc:279b}, hence \eqref{calc:281a}.
\end{proof}

\begin{corollary}[Signed comparison for excess \(d>u\)]\label{calcs:E3.21}
Suppose \(m<4i,\ i<u<m/2\) as in Lemma~\ref{calcs:E3.19}.
The signed comparison holds for every test of excess \(d>u\),
including when the minimizing parameter \(T\) is primitive.
\end{corollary}
\begin{proof}
We treat the remaining
interval \(u<d<2u-L_0\). We use the tame cubic reduction
of \eqref{eq:calculation-92} if needed, scaling the inequalities by the tame
ramification index. The determinant estimate
\(\Sw_F(\det T/\det T')\le d/2\)
holds before this extension, by the ground restriction
of the common field label or the ordinary laws in Proposition~\ref{calc:270}
as in \eqref{calc:281b}, and remains true at the scaled values.
Indeed \(d<2i\), since \(2u<m\) and \(L_0=m-2i\).
After extension, therefore, \(Z\) of \eqref{eq:calculation-92} still satisfies
\begin{equation*}
\fitmath{.987\linewidth}{\Sw_P\det Z\le L_0,\qquad
      s=(d+L_0)/2>3u/4,\qquad v_P C_Z\ge d .}
\end{equation*}
Here \(s<u\), so \(s/2<i\). No dihedrality of \(T'\)
is needed for this estimate. Now \eqref{calc:281c} over \(P\)
gives \eqref{calc:280b} for \(R\) since \(d>u\).

For \(V\), the restriction after the odd tame extension
and then to \(P\) is still the induction of a character
\(\beta\) from the unramified quadratic \(M/P\), possibly
split as a representation. Its height \(r'\) is at most
\(u/2\). Write \(x\) for its centre at the trace additive
character, \(p=\Tr_{M/P}x,\ n=N_{M/P}x\).
Then
\(w_P(Z\mathcal W(V_P))=\psi_P(n C_Z).\)
For clarity, induction and cancellation of the unramified
sign by equal conductors give the standard variation
of \(Z_M\) by \(\beta\) divided by that of \(Z\) by
\(\beta|_{P^\times}\). We use the ordinary variation formula
following \eqref{calc:281c} on each. The lifted field label on principal
units is the norm pullback, by unramified restriction.
For the restriction of \(\beta\) use \(p\) even if its
height drops. It is ordinary on \(U_P^{\lfloor r'/2\rfloor+1}\),
which suffices in that variation since \(s>r'\) and the
higher scalar formula reads the lower twist only on the
ordinary subgroup and the Fourier middle subgroup.
The result is
\begin{equation*}
\fitmath{.987\linewidth}{\Lambda_X\left(\frac{X(X+p)}{(X+x)(X+x^\sigma)}\right)
  \,\beta\!\left(N\left(\frac{X+p}{X+x}\right)\right),}
\end{equation*}
where \(\sigma\) is the unramified involution, and \(N\)
is the determinant of the quadratic algebra extended
to \(M\). This includes the split algebra and the case
of an unramified inducing field, which splits on extension.
The first phase is \(-n C_Z\), since the argument starts
with \(1-n/X^2\), and the second is
\(\Tr_{M/P}(x x^\sigma) C_Z=2n C_Z\).
Indeed \(s-r'>r'/2\), \(2(s-r')>s/2\)
and every omitted term has phase order at least
\(2s-3r'>0\). At height zero both contributions are
trivial on the principal arguments. This proves the
displayed formula. Again \(d>u\) kills the phase.
Induction and \eqref{eq:calculation-92} finish the comparison.
\end{proof}

\subsection{Tame transfer and variation below the second break}

\begin{lemma}[Transfer through a tame cubic]\label{calcs:E3.22}
Put \(b=(u+1)/2,\ q=\lfloor m/4\rfloor\) as in \eqref{calc:279a}.
For \(m=3i,\ i<u<m/2\), including primitive \(T\),
we have the signed comparison also for
\begin{equation}\label{calc:282a}
\fitmath{.86\linewidth}{i<d\le u,\qquad d+i>u+b .}
\end{equation}
\end{lemma}
\begin{proof}
Here \(d<a\). Put \(B=W-\Ind_{E/F}\theta\),
using \eqref{calc:274b}. It suffices to show
\begin{equation}\label{calc:282b}
\fitmath{.86\linewidth}{w_F(B\mathcal W(U))=1}
\end{equation}
for \(U=R\) and \(U=V\) of \eqref{calc:274f}. Indeed all slopes
of \(W\) are \((m+d)/4>i\) by \eqref{calc:276a}, so they exceed
\(\Sw D\) for \(D=\det R\). We use \eqref{calc:274c} for
\(R\) and the two unramified variation formulas of \eqref{calc:274f}
for \(V\), with equality of the quadratic squares as there.
The correction sign on the quartic is invisible at the
even pair Swan.

We will also use a split \(U=\beta_1+\beta_2\) of
scalar heights \(b,b-1\). The coefficient norm \(n_U\)
below means the product of ordinary centres for the
split input, the norm of the centre for the unramified
induction, or the compact coefficient norm for
\(R\). Put \(s_U=-v_F n_U\), respectively \(u\),
\(2\Sw\beta\), or \(u\). At tame height
zero the unramified induction contributes one directly
by stability. In the split case
\(\mathcal W(U)=-(\beta_1-1)(\beta_2-1)\).
All slopes of the inputs are at most \(b<i\), since
\(b+u<d+i\le u+i\).

Take \(J/F\) the imprimitivizing tame cubic for primitive
\(T\), and \(J=F\) otherwise. Write \(e_0=e(J/F)\),
and use trace normalization over \(J\). Over \(J\) let
\(P/J\) be the quadratic inducing field of break \(e_0 i\).
We use notation \(s_P,\ D_0=c_{\kappa_P}/N_{P/J}s_P\)
as in \eqref{calc:278i}, with normalized additive character on \(P\).
Write \(Z\) for the quadratic input of \eqref{calc:280a} over \(P\).
The determinant argument in \eqref{calc:281b} gives
\(s=\operatorname{slope} Z=e_0(d+i)/2,\qquad v_P C_Z\ge e_0 d.\)
Indeed \(d/2<i\) and \(s/2<e_0 i\). Thus \(s>3e_0u/4\).
By \eqref{calc:281c}, the split calculation there and the unramified
calculation following it, the arithmetic correction on
\(J\) is
\(\psi_P^\circ(n_{U_P} C_Z).\)
For the split formula we have \(2s>e_0(u+b)\), as required.
Restriction of \(U\) retains the indicated slopes after
tame scaling. In particular the odd quadratic remains
wild-irreducible, by shallow restriction at the quadratic
step.

For all three inputs the phase over \(J\) is
\(\psi_J(n_U D_0 N_{P/J}C_Z)\). In fact only
\(t=s_U-d\ge0\) needs checking. Then
\begin{equation*}
\fitmath{.987\linewidth}{b+t<i,\qquad 2t<b-1\quad(s_U=u),\qquad
        2t<\Sw\beta\quad(s_U=2\Sw\beta).}
\end{equation*}
The first two inequalities follow from \(u+b<d+i<2d\);
for the last use \(3\Sw\beta<2d\).
In particular \(t<i/2\). Thus \eqref{calc:278i} applies to
\(n_{U_P} C_Z\). At relative precision \(>e_0t\)
the low norm calculation of \eqref{calc:273h} gives
\(N_{P/J}n_{U_P}\equiv n_{U_J}D_0^2\).
This uses its scalar version for each split character
or over the unramified quadratic for the induced one.
For \(R_J\) we have \(t<u/4\) and \(u/2+t<i\).
The tame norm comparison of \eqref{calc:273h} and \eqref{calc:278k} gives
\(n_{U_J}\equiv n_U\) at the same precision. This
proves the phase identity.

For the negative term of \(B\) take \(c_\theta\)
ordinary for \(\theta\) at \(\psi_E^\circ\), and
\(D_1=c_{\kappa_E}/N_{E/F}s_0\), \(s_0=z/f'(z)\).
The same calculation gives
\(\psi_F(n_U D_1 N_{E/F}(1/c_\theta))\) before inversion:
use \eqref{calc:273m} at height \(d\), then \eqref{calc:278i} and the same
low norm bounds, since \(l\ge i\). The tame descent of
\eqref{eq:calculation-92} now yields, for all three inputs,
\begin{equation*}
\fitmath{.86\linewidth}{w_F(B\mathcal W(U))=\psi_F(n_U C_*),\qquad
 C_*=\frac{1}{[J:F]}\Tr_{J/F}
                 (D_0 N_{P/J} C_Z)-D_1 N_{E/F}(1/c_\theta).}
\end{equation*}
The quotient has two-power order by 4.2. Thus division
by the odd degree in the trace recovers the ground phase.
If \(s_U<d\) both sides are one by the same formulas and
\(v_F C_*\ge d\).

The coefficient \(C_*\) can be kept over the unramified
quadratic \(K/F\). Indeed the odd cubic stays a field,
the quadratic coefficients and scalar centres lift
unchanged, and the trace of the inverse is unchanged
also in the split lift of an unramified induction.
We use the split input there. Its second difference is
one by the signed pair theorem over \(K\) and \eqref{calc:274b}.
When \(b=q+1\) use exactly the shear of \eqref{calc:279c}: the
extra character has height at most one and disappears
in the second difference since \(d>b,\ d-q\ge2\).
Consequently \(\psi_K(n_U C_*)=1\) as the product
of the two scalar centres runs over the entire shell
of order \(-u\). Differences of units span
\(\OO_K\) because its residue cardinality is at
least four. Hence \(v_F C_*>u\), proving \eqref{calc:282b}.
\end{proof}

\begin{lemma}[Variation below the second break]\label{calcs:E3.23}
Keep \eqref{calc:279a}, with \(i<d<L_0\). The signed comparison
also holds whenever
\begin{equation}\label{calc:282d}
\fitmath{.86\linewidth}{4b<2i+d,\qquad b=(u+1)/2 .}
\end{equation}
In particular this gives every test strictly between
the two breaks when \(2u+2\le3i\).
\end{lemma}
\begin{proof}
The point is to
choose the scalar heights used for coefficient extraction
according to \(u\), independently of the source
Swan.

In this interval \(W-\Ind_{E/F}\theta\)
is a signed sum of three induced characters as in \eqref{calc:279a},
two over \(P\) of heights \(d,L_0\), and one over \(E\)
of height \(d\). Both quadratic fields have break \(i\).
We use \eqref{calc:278c} for this virtual representation over the
unramified extension of degree four, by the first
paragraph of the proof of \eqref{calc:279c}. This is available
for all scalar heights at most \(b\), since
\(4b<2i+d<m\).

We apply the normalized variation argument \eqref{calc:278e}--\eqref{calc:278l}
with lower bound \(d\) on the three heights, upper bound
\(b\) on the scalar heights used for extraction, and
\(2i+d\) in the valuation estimates in place of \(m\).
The actual Swan and ordinary subgroup stay unchanged.
Here are the bounds verifying this substitution.
For the input of slope \(r=u/2\), or split inputs with
equal scalar heights \(r\le b\), one has
\(4r<2i+d\le3d\). Thus \eqref{calc:278e} and \eqref{calc:278f} apply to all
three characters. In \eqref{calc:278i}--\eqref{calc:278j} for a constituent
of height \(h=d\) or \(L_0\), put \(t=2r-h\).
When \(t\ge0\),
\begin{equation*}
\fitmath{.987\linewidth}{t<i/2,\qquad 3r+t<3i,\qquad 2i-2r-t>0,\qquad
  2h+i>4r.}
\end{equation*}
Indeed \(5r<2i+d+r<3i+d\), since \(r<i\).
The bounds \(2g>t,\ g>2t-r,\ 2h-3r+g>0\)
for \(g=\min(r/2,i-r)\) follow from the same
inequalities. Hence \eqref{calc:278h} holds with
\(v(Z)\ge d,\ v(Y)\ge i+d\). Those bounds persist
under multiplication and inversion by \eqref{calc:278l}.

For the initial extraction at
\(s=\lfloor3b/2\rfloor\), take heights
\(b_1=\lceil s/2\rceil,\ b_2=\lfloor s/2\rfloor\).
Only \(s\ge d\) needs consideration.
Here \(s+b_1<i+d\), since
\(s+b_1\le 9b/4+1/2\) and \(4b<2i+d,\ d>i>b\).
Thus \eqref{calc:273m} and the low norm comparisons at precision
\(s-h\) apply as in \eqref{calc:278l}, giving \(v(Z)>3b/2\).
For the final extraction at heights \(b,b\),
\(e>b/2\) and \(3b-(i+d)<e\) by \(2e\ge i\)
and \(4b<2i+d\). The three residue monomials in
\eqref{calc:278l} therefore separate unchanged, giving
\(v(Z)>2b,\ v(Y)>3b\). This proves \eqref{calc:279b}, hence
the signed comparison.
\end{proof}

\begin{corollary}[Signed comparison below the first-break threshold]\label{calcs:E3.24}
In the even row of \eqref{calc:275b}, write \(b=(u+1)/2\) and
\(q=\lfloor m/4\rfloor\). The following are full
two-sided families with all signed tests, including the
determinant and the full scalar orbits:
\begin{equation}\label{calc:282e}
\fitmath{.86\linewidth}{{\begin{array}{ll}
    m>4i, & u\le m-2i,\\
    m<4i, & u\le i\ \text{or}\ 3u+1<4i,\\
    m=3i, & 3u+1\le4i .
 \end{array}}}
\end{equation}
The last line includes primitive tests and allows
nonintegral \(i\).
\end{corollary}
\begin{proof}
The first two previously proved ranges
are \eqref{calc:275b} and \eqref{calc:277a}. We check the enlargement.

Assume \(u>i\) and \(u+b\le2i\), with strict inequality
required if \(m>3i\). Then \(2u<m\) and \(b\le q\).
Indeed \(3b-1\le2m/3\); if \(b=q+1\) with \(2u<m\)
we would have \(m=4q+3\) and \(3q+2\le(8q+6)/3\),
forcing \(q=0,\ m=3,\ u=i=1\).
We use Proposition~\ref{calcs:E3.11}, \eqref{calc:275c}, Corollary~\ref{calcs:E3.21} and \eqref{calc:278a} to reduce to
\(i\le d\le u\) with \(d=S(T,T')-m\).
For \(m=3i\) equality \(d=i\) is in the endpoint of
\eqref{calc:278a}, while \(d>i\) is \eqref{calc:282a}.

Suppose \(3i<m<4i\). For \(i<d\le m-2i\) use \eqref{calc:279a},
since \(2d>u+b\). For \(d>m-2i\) use \eqref{calc:281a}, since
\(d+m-2i>u+b\). At \(d=i\) the same argument as \eqref{calc:279a}
works as follows. We still have \(d<L_0=m-2i\),
so the test is induced from \(P\) and the two Mackey
heights are \(i,L_0\). We have \(b<i\), and
\(t=u-i\) satisfies \(2t<b-1,\ b+t<i\).
Thus the separate low norm comparisons in \eqref{calc:273h}
already apply to both ramified fields. In the notation
of \eqref{calc:279c} take scalar centres of product \(x n_F\),
where \(n_F\) here is the norm of the coefficient
of \(R\), and \(x\) is a unit over the unramified quadratic.
On either ramified field \(M\) their product \(p_M\)
satisfies
\(N_{M_K/K}(p_M/n_M)\equiv x\pmod {U_K^{t+1}},\)
since the two normalizing multipliers cancel.
For a desired trace-one unit \(y\) of \(K/F\), take
\(x=y^2\). The norm detects all grades through \(t<i\),
so \(p_M/n_M\equiv y\bmod U_{M_K}^{t+1}\) in both
fields. The second difference \eqref{calc:279c} applies unchanged
because \(b\le q\) and \(u+b<2i\). Taking the trace
as there proves the signed identity. This completes
\eqref{calc:282e}, with descent and scalar covariance by Proposition~\ref{calcs:E3.11}
and \eqref{calc:275b}.
\end{proof}

\begin{lemma}[Quadratic input in scalar variation]\label{calcs:E3.25}
We use the additive normalization and input data of \eqref{calc:278e}. Let \(U\) have common slope \(r>0\), and let \(Z\) be a quadratic input of common slope \(s\), with \(4r<3s\). If both inputs are wild-irreducible, assume that they are dihedral. For the conjugate values \(z_1,z_2\) of the inverse coefficient of \(Z\), put \(z_*=z_1+z_2\) and \(y_*=z_*^2-z_1z_2\). Then
\[
 w\bigl(Z(U-1-\det U)\bigr)=\frac{\psi(nz_*-np y_*)}{M_U(nz_*)},
\]
where \(p,n,M_U\) are the trace, norm and normalized variation attached to \(U\) in \eqref{calc:278e}.
\end{lemma}
\begin{proof}
There is a strengthening of \eqref{calc:282a} using the whole
normalized variation \eqref{calc:278e}, instead of only its high
linear term. Here is the local identity needed for it.

Work at additive conductor ideal \(\pp\). Let
\(U\) be one of the inputs in \eqref{calc:278e} with both slopes
\(r>0\) and data \(G,\xi,p=\Tr G,n=NG\).
For an unramified induction take its inducing character
and centre on the unramified quadratic, and for a split
pair the two characters and centres. Let \(Z\) be a
quadratic input of common higher slope \(s\), with full
coefficient \(X\) and label \(\Lambda_X\) as in \eqref{calc:281b}.
Assume \(4r<3s\). When both inputs are wild-irreducible
assume they are dihedral. Let \(z_1,z_2\) be the conjugate
values of \(X^{-1}\), and put \(z_*=z_1+z_2\) and
\(y_*=z_*^2-z_1z_2\). Then
\begin{equation}\label{calc:283a}
\fitmath{.86\linewidth}{{\qquad
     w(Z\mathcal W(U))=
           \psi(nz_*-np y_*)/M_U(n z_*).
       \qquad}}
\end{equation}
Here \(\mathcal W(U)=U-1-\det U\), and \eqref{calc:278e} is used
with lower bound \(s\) for the reciprocal orders.
The result is also valid for a scalar-dominant high
input, using its full coefficient, and when the split
pair has coincident characters.

To prove the formula, denote by \(N_X\) the determinant
in the high quadratic algebra, extended to the low algebra
when necessary. For a low unramified induction let \(\delta\) be the
unramified quadratic sign and \(\omega=\det U/\delta\).
Otherwise put \(\delta=1,\ \omega=\det U\).
In all three cases \(\omega\) is the restriction of
\(\xi\) to scalars. The unequal-depth calculation gives
\begin{equation*}
\fitmath{.987\linewidth}{\frac{w(ZU)}{w(Z)w(Z\delta)}
  =\psi(2p)\,
    \Lambda_X(1+p/X+n/X^2)^{-1}
             \xi\big(N_X(X+G)\big)^{-1}.}
\end{equation*}
For the two ramified inputs this is exactly the signed
dihedral calculation and the two formulas in the proof of
Proposition~\ref{calcs:A2.6}, dividing
the first there by the square of the upper standard
factor. In the second there the extra scalar label is
included in \(\Lambda_X\). If \(Z\) is split, multiply
the two upper scalar comparisons for \(U\). If \(Z\)
is induced from the unramified quadratic and \(U\) is
ramified, use the upper scalar comparison after unramified
lifting of \(U\), with the unramified sign trivial on
the argument \(1+G/X\); the value at the scalar \(X\)
is the lifted determinant. If \(U\) is split, multiply
the two standard variations for \(Z\) of \eqref{calc:281a}.
If \(U\) is induced from the unramified quadratic,
use that standard variation over the extension. The
denominator is exactly the one obtained by inducing the
trivial character in place of the inducing label, since its
induction is \(1+\delta\). This retains the unramified
sign also when \(Z\) has odd Swan.

Divide this formula by
\(w(Z\det U)/w(Z\delta)=w(Z\omega)/w(Z)\);
the unramified variation cancels by the common conductor.
We use the centre \(p\) for \(\omega\) with its ordinary law
on grades \(>r/2\), sufficient even if the height drops.
The standard variation now gives exactly
\begin{equation*}
\fitmath{.987\linewidth}{\Lambda_X\!\left(1+\frac n{X(X+p)}\right)^{-1}
           \xi\!\left(\prod_{j=1}^2
                     \frac{1+pz_j}{1+Gz_j}\right).}
\end{equation*}
The first argument is ordinary since \(2s-2r>s/2\).
Its phase is \(-nz_*+np(z_1^2+z_2^2)\) modulo
\(\pp\). We use
\begin{equation*}
\fitmath{.987\linewidth}{\frac{1+pz_j}{1+Gz_j}
    =\frac{1+\bar G z_j}{1+n z_j^2/(1+pz_j)} .}
\end{equation*}
The product of the two denominators is a ground element;
its inverse label contributes \(-np(z_1^2+z_2^2)\).
In the numerator remove \(1+\bar G z_*\). The remaining
increment begins with \(\bar G^2 z_1z_2\), of order at
least \(2s-2r>r/2\) in base units, and contributes
\(np z_1z_2\). These products are symmetric, so every
label evaluation takes place in its own algebra. The
omitted phase terms in all three evaluations have order
at least \(3s-4r>0\). Finally \eqref{calc:278e} evaluates the
remaining label at \(1+\bar G z_*\), with phase
\(2nz_*-np z_*^2\) divided by \(M_U(nz_*)\).
Addition gives \eqref{calc:283a}, including the sign of the mixed
term. This step only needs ordinary precision above
half the full slope for a scalar-dominant label, since
the scalar norm error then has order greater than its
height.
\end{proof}

\subsection{Unequal depths and the range of the comparison}

\begin{lemma}[Comparison beyond the second break]\label{calcs:E3.26}
For \(m<4i,\ i<u<m/2\) suppose
\(b=(u+1)/2\le q=\lfloor m/4\rfloor .\)
Then every \(d>L_0=m-2i\) gives the signed
comparison. This includes primitive minimizing tests.
\end{lemma}
\begin{proof}
We prove the assertion for \(L_0<d\le u\), since
Corollary~\ref{calcs:E3.21} already gives the rest.

As in \eqref{calc:282a} let \(B=W-\Ind_{E/F}\theta\).
Here \(d\le u<a\), the common group applies, and
\(W\) has the sole slope \((m+d)/4>(m-i)/2\) by \eqref{calc:276a}.
It suffices to prove \eqref{calc:282b} for both of its inputs.
Over an unramified extension \(k/F\) of degree four we have
\begin{equation}\label{calc:284a}
\fitmath{.86\linewidth}{w_k(B_k(\beta_1-1)(\beta_2-1))=1
                          \quad(\Sw\beta_j\le q)}
\end{equation}
by \eqref{calc:274b}, the unramified lifting theorem and the signed
quadratic theorem over \(k\). The label quotient is the
norm pullback of \(\theta\), and the residual scalar
in \eqref{calc:274b} is multiplicative.

\proofstep{1}{Choosing the odd tame extension}\hypertarget{proofstep:5694114}{} 

Take a common tame extension \(J/F\) of odd degree making
\(T,T'\) and \(R\) dihedral. Each primitive input admits
an imprimitivizing cubic. If the residue field contains
the cube roots of unity, these cubics lie in the compositum
of the unramified cubic and a totally ramified cyclic
cubic, by the structure of \(F^\times/F^{\times3}\).
Otherwise all totally ramified tame cubics are isomorphic:
cubing is bijective on residue units and on principal
units, so a uniformizer can be adjusted to have cube
\(\varpi\). We use one such cubic, since the stabilizers
can be conjugated separately. Adjoin the unramified cubic
if necessary. Thus the degree divides nine, and after
unramified quadratic extension the odd extension is
abelian. Wild irreducibility is unchanged. No compact
lift to this tame field is assumed.

Write \(e_0=e(J/F)\). Over \(J\) let the first parameter
be induced by \(\chi\) from \(P/J\) of break \(e_0 i\).
If the original \(T\) is induced take its base changed
field. If primitive use the single projective break.
Write \(Z=\chi(T'|_{W_P})^\vee\). This is split or
dihedral because \(T'_J\) is dihedral. Both slopes
are \(s=e_0(d+L_0)/2\) by \eqref{calc:280a}. For an input \(U\)
in \eqref{calc:282b} or a split scalar pair of equal height at
most \(q\), use \(r\le q\) for its slope before scaling.
For \(r=0\), both \(W\) and \(\Ind_{E/F}\theta\) have
only positive slopes. Hence \cite[4.6]{DeligneHenniart}
gives \eqref{calc:282b} directly for this tame input.
In the coefficient calculation take \(r>0\). The
restriction to \(P\) has slopes \(e_0r\) since
\(r<i\). For \(R\) it remains wild-irreducible and
is now dihedral. For \(V\) it is an unramified induction.
Thus the hypotheses of \eqref{calc:283a} hold, since
\(4r<m\le3L_0\). With \(X\) a full compact coefficient
for \(Z\) at the normalized character on \(P\), we obtain
\begin{equation*}
\fitmath{.987\linewidth}{w_J(W_J\mathcal W(U_J))
 = \frac{\psi_P^\circ(n_P z_*-n_Pp_P y_*)}
           {M_{U_P}(n_P z_*)},\qquad
 v_P z_*\ge e_0 L_0,\quad v_P y_*\ge2e_0L_0 .}
\end{equation*}
Here the norm \(n_P\) and trace \(p_P\) belong to the
low input, and \(z_*,y_*\) to \(X\) alone. The bounds
follow already from \(s\ge e_0 L_0\).

\proofstep{2}{Two coefficients on the ground field}\hypertarget{proofstep:5696170}{} 

Apply \eqref{calc:278i}--\eqref{calc:278j} with the scaled indices. The result
on \(J\) has the form \eqref{calc:278h}, now with
\begin{equation*}
\fitmath{.987\linewidth}{Z_J=D_0 N_{P/J} z_*,\qquad
    Y_J=D_0^2 N_{P/J} y_*-Z_J/c_{\kappa_P}.}
\end{equation*}
Indeed the determinant step at the end of \eqref{calc:278j} only
uses the lower bound on the order of \(y_*\), so the
replacement of \(z_*^2\) there by \(y_*\) is valid.
Equivalently read \(1+n_P y_*\) by the determinant.
Its norm term after transfer is \(n_J D_0^2 N y_*\)
up to the same harmless unit error \(A_0\). These
coefficients have orders at least \(e_0 L_0\) and
\(e_0(m-i)\), respectively.

We use \eqref{calc:278k} with \(J\) in place of the cubic there.
For precision, this works for the odd compositum just
chosen. Over the unramified quadratic base the extension
is Galois of degree \(N=[J:F]\) dividing nine. In \eqref{calc:273h}
replace the cube by the \(N\)-th power: invariance of
the norm class, induction of low scalar variations and
tame transfer of the leading digit give exactly the same
precision, since \(N\) is odd. In \eqref{calc:278k} multiply all
\(N\) conjugates and use the polarization \eqref{calc:278e}; the
cross terms are the sum over all unordered pairs.
The root of odd order is unique in the two-primary
group. Descent through the unramified quadratic step is
unchanged since the two expressions for the second
elementary symmetric function still agree by grouping.
This proves \eqref{calc:278k} for \(J/F\).

Consequently the upper term of \(B\) over \(J\), in
ground notation, has coefficient pair
\begin{equation*}
\fitmath{.987\linewidth}{Z_1=\Tr_{J/F} Z_J,\qquad
    Y_1=\Tr_{J/F}Y_J+e_{2,J/F}(Z_J).}
\end{equation*}
The character normalization in passing to ground \(n,p\)
is the one in \eqref{calc:278k}: the possible change in the linear
phase cancels the change in the normalization of \(M\).
The error in the \(npY_J\) term is invisible since
\(m-i>5r/2\), and the reciprocal bound is still \(L_0\).
The ground value raised to the power \(N\) is this value
over \(J\) by \eqref{calc:280a}. By the product law of \eqref{calc:278l} the
ground coefficients themselves can therefore be taken as
\begin{equation*}
\fitmath{.987\linewidth}{Z_2=Z_1/N,\qquad
      Y_2=(Y_1-\tbinom N2 Z_2^2)/N .}
\end{equation*}
This preserves both bounds, since \(2L_0\ge m-i\).
All values have two-power order by 4.2 or the explicit
formula. The negative term of \(B\) is handled directly
by \eqref{calc:278f}, \eqref{calc:278i}--\eqref{calc:278j} over \(E/F\), with height
\(d\ge L_0\) and quadratic break \(l\ge i\).
It too has the two required bounds. We have therefore
proved
\begin{equation}\label{calc:284b}
\fitmath{.86\linewidth}{{w_F(B\mathcal W(U))=
      \psi_F(n Z_*-npY_*)/M_U(nZ_*),\qquad
      v Z_*\ge L_0,\quad v Y_*\ge m-i.}}
\end{equation}
The two coefficients are independent of \(U\) and work
over \(k\) as well. In fact all chosen fields retain
their indicated degrees, and the high coefficient \(X\)
persists under unramified extension of degree four by
the rank-two lifting law for its odd core. For
a scalar leading term use the same scalar centre.
A split or unramified pair uses its two centres, counting
both embeddings on restriction. Thus the symmetric
quantities in \eqref{calc:283a} are unchanged.

Finally extract the coefficients by \eqref{calc:284a} as in \eqref{calc:278l}.
For the preliminary split test of unequal scalar heights
\(b_1,b_2\) summing to \(s_1=\lfloor3q/2\rfloor\)
use \(s_1+b_1<m-i\le2L_0\). Hence the split formula
following \eqref{calc:281c} applies on \(P\) with the scaled heights.
It gives just the linear term \(n_P z_*\), even without
the equal-height hypothesis in \eqref{calc:284b}. The low norm
comparison at precision \(s_1-L_0\) is available exactly
as in \eqref{calc:278l} when this difference is nonnegative. Transfer
and descent therefore give \(\psi_k(nZ_*)\). This forces
\(v Z_*>3q/2\). For the split test of heights \(q,q\)
apply the full formula \eqref{calc:284b}. The three residue monomials
of \eqref{calc:278l} then give \(v Z_*>2q,\ v Y_*>3q\).
This proves \eqref{calc:282b} for \(R,V\), and hence the
signed comparison for \(d>L_0\).

In particular, when \(m=3i\) we have \(L_0=i\), so this
settles all tests with \(d>i\) under \(2u<m,\ b\le q\).
For \(d<i\) and for the endpoint \(d=i\) when integral,
use \eqref{calc:278a}. The assertion also covers a fractional projective
break, in which case no integer \(d=i\) occurs.
\end{proof}

\begin{lemma}[Comparison from unequal scalar heights]\label{calcs:E3.27}
Keep \(m<4i,\ i<u<m/2,\ b=(u+1)/2,\ q=\lfloor m/4\rfloor\),
\(L_0=m-2i\). The signed comparison holds in either of the following ranges.
\begin{equation}\label{calc:285a}
\fitmath{.86\linewidth}{\begin{aligned}
       i\le d&<L_0,\qquad 4b\le 2i+d,\\
            d&>L_0.
 \end{aligned}}
\end{equation}
In the first line \(3i<m\) and \(i\) is integral.
\end{lemma}
\begin{proof}
For \(d=i\) the lower rank-two restriction in \eqref{calc:279a}
still splits since \(d<L_0\). The equality allowed in
the first line and the extra digit in the second line
come from probing with two different scalar heights.

Only \(d\le u\) requires proof by Corollary~\ref{calcs:E3.21}. In both lines
\(w=2b-1=u,\qquad  w+2b<2i+d,\qquad b<i .\)
For the first, \(4b\le2i+d<m\) and \(i>m/4\).
For the second, we need only treat \(b=q+1\) by Lemma~\ref{calcs:E3.26},
so \(4b-1=m=2i+L_0<2i+d\); also \(d\le2b-1\)
implies \(i>b\). Thus \(d>b\) throughout. We will use
the two-field calculation of \eqref{calc:278a} for the first line
and the higher quadratic calculation \eqref{calc:283a}--\eqref{calc:284a} for
the second. Write \(B=W-\Ind_{E/F}\theta\).
The slopes of \(W\) are greater than \(q\) since
\(d\ge i\), by \eqref{calc:276a}. Thus \eqref{calc:282b} suffices, by the
same unramified descent of the signed variation.
A tame auxiliary input already gives one by
\cite[4.6]{DeligneHenniart}, since the slopes of \(W\)
and of \(\Ind_{E/F}\theta\) are positive.

\proofstep{1}{The initial two coefficients}\hypertarget{proofstep:5702346}{} 

We use the notation \(Z_*,Y_*\) of \eqref{calc:284b}. In the first
line we use three scalar terms instead of the higher
quadratic term. Two are over \(P\) of heights \(d,L_0\)
and one is over \(E\) of height \(d\), as in \eqref{calc:279a}.
Both ramified fields have break \(i\). For split
ground inputs of equal height at most \(b-1\), and
for \(R,V\) as in \eqref{calc:274e}, the calculation gives \eqref{calc:284b} with
\begin{equation*}
\fitmath{.86\linewidth}{v_F Z_*\ge d,\qquad v_F Y_*\ge i+d .}
\end{equation*}
Indeed replace the lower bound \(L\) in \eqref{calc:278e}--\eqref{calc:278j}
by \(d\) and the bound \(m\) in the inequalities there
by \(2i+d\). All input slopes \(r\) satisfy
\(4r<2i+d\le3d\). For the additional bounds of \eqref{calc:278j}
use \(t=2r-d\) when nonnegative. Then \(t<i/2\),
\(3r+t<3i\) and \(2i-2r-t>0\), since \(r<i\) and
\(4r<2i+d\). The determinant term has order bound
\(2d+i>4r\), and the stated estimates with
\(g=\min(r/2,i-r)\) follow as there. Thus each
scalar term transfers with orders \(d,i+d\).

For the second line use \eqref{calc:283a}--\eqref{calc:284a} also for the
actual \(r=u/2\). Indeed \(4r<m\) still holds, and
\(b\le q\) was only needed to finish the extraction
in \eqref{calc:284a}. The resulting bounds before extraction are
\(L_0,m-i\) as there. The auxiliary tame extension in
\eqref{calc:284a} is fixed also when testing split inputs.

In both cases the same coefficients work over the
unramified field \(k/F\) of degree four and \eqref{calc:284a}
holds up to height \(b-1\). Thus
\begin{equation}\label{calc:285c}
\fitmath{.86\linewidth}{v_F Z_*>2(b-1),\qquad v_F Y_*>3(b-1).}
\end{equation}
For the second line this is exactly the extraction in
\eqref{calc:284a}, since \(b-1=q\). For the first it is the extraction
of \eqref{calc:282d} with maximum scalar height \(b-1\), now also
at \(d=i\). In detail put \(c=b-1\) and
\(s_1=\lfloor3c/2\rfloor\). The preliminary extraction
is needed only when \(s_1\ge d\); then
\(s_1+\lceil s_1/2\rceil<i+d\) since \(4c<2i+d\)
and \(c<i\). The low norm comparisons apply exactly as
in \eqref{calc:282d}, giving \(v Z_*>3c/2\). For the final
equal-height test use \(e>c/2\) and \(3c-(i+d)<e\).
These bounds use \(4c<2i+d,\ d\ge i,\ 2e\ge i\).
This gives \eqref{calc:285c}.

\proofstep{2}{The two heights \(b,b-1\)}\hypertarget{proofstep:5704658}{} 

Now take a split input of heights \(b\) and \(b-1\) over \(k\).
Its second difference is still one. When \(b\le q\)
use \eqref{calc:284a}. When \(b=q+1\), use the height-one correction
of \eqref{calc:279c} as in \eqref{calc:282a}, valid since \(d>b\).
We check that the same \eqref{calc:284b} holds for this input.
All estimates below are in ground units, with tame
scaling understood.

First, on a field with a scalar or quadratic higher
coefficient of slope \(H\), use split centres \(x,y\)
of orders \(-b,1-b\), so \(n=xy,\ p=x+y\).
In \eqref{calc:278e}, \eqref{calc:278f} and \eqref{calc:283a} the required bounds hold
provided
\(3H>w+2b,\qquad H>b .\)
For a scalar term \(H\ge d\) in either line. For the
quadratic term \(H=(d+L_0)/2>L_0\) in the second
line, so \(3H>m=w+2b\). To check the estimates explicitly,
\(2H-w>H/2\), \(2(H-b)>(b-1)/2\) and
\(2(H-b+1)>b/2\). The mixed increment from the other
component squared is therefore ordinary on each component.
The worst cubic remainder, after applying either character,
has order at least \(3H-w-2b>0\). In the normalized
variation at a reciprocal of order \(D'\ge H\), the
extra scalar norm argument is ordinary since
\(D'-b>(w-D')/2\), and the discarded term has order
at least \(3D'-2w>0\). Thus the same polarization and
the proof with symmetric products in \eqref{calc:283a} apply.
In particular products are combined before descent,
retaining the mixed term \(z_1z_2\). For the quadratic
term \(z_*\) has order at least \(d\) by \eqref{calc:281b}, using
\(d<2i\) and the determinant computation, also after the
odd tame extension. Moreover \(y_*\) has order at least
\(d+L_0\).

For the ramified transfer put
\(t=w-d,\qquad g=\min((b-1)/2,i-b).\)
The two centre norm estimates in \eqref{calc:273h} now give the
bound \(v(A_0-1)\ge g\) of \eqref{calc:278j}. We have
\begin{equation*}
\fitmath{.987\linewidth}{t<i/2,\quad 2g>t,\quad g>2t-(b-1),\quad
   w+b+t<3i,\quad 2i-w-t>0.}
\end{equation*}
For example the two bounds involving \(i-b\) follow
from \(2i+d>4b-1,\ i+2d>4b-1\); the bounds involving
\((b-1)/2\) follow from \(d>(4b-1)/3\).
Here \(t\) bounds the height of the auxiliary scalar,
using the stronger trace estimate on \(z_*\).
The extra variation against \(\kappa_P\) in \eqref{calc:278j}
is the split third difference of \eqref{calc:273e}, with heights
\(b,b-1,t\). Indeed \(w+b+t<3i\), and its phase is
trivial by \(2i-w-t>0\). For the individual Tate factors
use \(t<i/2\). The change of the centre of the normalized
variation by the unit \(A_0\) is invisible: its difference
has height bounded by \(t-g<(b-1)/2\), and the polar
phase has positive order by \(g>2t-(b-1)\).
Also \(A_0/(1+p/c_{\kappa_P})\) is ordinary for the
auxiliary scalar by \(2g>t\).

For a uniform notation let \(D_2=2d\) in the first
line and \(D_2=d+L_0\) in the second. The determinant
step uses \(v y_*\ge D_2\), or the identical bound
on the square of the reciprocal in a scalar term.
Indeed
\begin{equation*}
\fitmath{.987\linewidth}{D_2+i>w+2b,\qquad D_2-w>b/2,\qquad
       D_2-w-b+g>0 .}
\end{equation*}
For the second line these follow from \(d>L_0\ge i\)
and \(2i+L_0=4b-1\); for the first use \(d\ge i\)
and \(2i+d>4b-1\). Indeed the increment has order
at least \(D_2-w\), so its trace has order at least
\(\lfloor(D_2-w+i+1)/2\rfloor>b\) by the different.
Thus even the character of height \(b\) kills the trace.
The norm term still permits discarding \(A_0-1\). These checks give precisely the
same two-coefficient rule as for equal heights. They
also hold with a larger quadratic break \(l\) in the
term over \(E\). In the tame step the split centres lift
unchanged. The polarization argument of \eqref{calc:278k} uses
the bounds above on the two separate components and
\(3d-w-2b>0\) for the denominator errors. Hence the
same trace and second symmetric function descend, and
\eqref{calc:284b} holds as claimed.

\proofstep{3}{Extracting the last digit}\hypertarget{proofstep:5708449}{} 

The estimates \eqref{calc:285c} put \(xyZ_*\) in the integer ring,
so \(M_U(xy Z_*)=1\). Thus for all such centres over \(k\)
\begin{equation*}
\fitmath{.987\linewidth}{\psi_k\big(xy Z_*-(x^2y+xy^2)Y_*\big)=1.}
\end{equation*}
The three terms have orders at least \(0,-1,0\),
respectively, by \eqref{calc:285c}. Since \(2e\ge i>b\ge2\),
we have \(e\ge2\), so even the term of order \(-1\)
is killed on multiplying the argument by two. Varying the
two Teichm\"uller factors separates the three terms by
exactly the residue trace argument of \eqref{calc:278l}. Varying
the centres themselves now gives
\(v_F Z_*>2b-1,\qquad v_F Y_*>3b-1 .\)
For the second bound one may keep \(x\) fixed and vary
\(y\) in its shell in the term \(x^2y\). These estimates
make \eqref{calc:284b} trivial for the actual input of slope
\(b-1/2\) and for the unramified induction of slope at
most \(b-1\). This proves \eqref{calc:285a}.
\end{proof}

\begin{corollary}[Signed comparison through \(2u+2\le3i\)]\label{calcs:E3.28}
The resulting full signed comparison with inverse and
scalar covariance extends \eqref{calc:282e} to
\begin{equation}\label{calc:286a}
\fitmath{.86\linewidth}{{\begin{array}{ll}
       m>4i, & u\le m-2i,\\
       m<4i, & u\le i\quad\text{or}\quad 2u+2\le3i .
 \end{array}}}
\end{equation}
\end{corollary}
\begin{proof}
Indeed in the new second interval \(4b\le3i\le m\),
so \(b\le q\). For \(d<i\) use \eqref{calc:278a}, for
\(i\le d<L_0\) use \eqref{calc:285a}, at \(d=L_0\) use the
endpoint of \eqref{calc:278a} if this is integral, and above it
use Lemma~\ref{calcs:E3.26}. This includes every primitive minimizing
test with \(2u<m\) except possibly \(m=4q+3,\ u=2q+1\).
The transfer to classes and full scalar orbits is
unchanged by Proposition~\ref{calcs:E3.11} and \eqref{calc:275b}.
\end{proof}

\subsection{Tensor comparison and polynomial transfer}

\begin{proposition}[Tensor comparison without the rounding restriction]\label{calcs:E3.29}
For \(m<4i,\ 2u<m\), the correction \(Q(R)\) of
\eqref{calc:273a} is always one. All tests of excess \(d<i\)
and of excess \(d\ge L_0=m-2i\) agree with signs.
In the strict two-break case \(3i<m<4i\) the signed
comparison further holds at \(i\le d<L_0\) if
\begin{equation}\label{calc:288a}
\fitmath{.86\linewidth}{2u<2i+d\quad\text{or}\quad 3u<4d .}
\end{equation}
\end{proposition}
\begin{proof}
Indeed we can work directly with
\begin{equation*}
\fitmath{.987\linewidth}{C=\Ad^0T-\kappa_E,\qquad
  B=W-\Ind_{E/F}\theta,\quad
  W=T(T')^\vee .}
\end{equation*}
We use \(C\) for the sign and \(B\) only at \(q<d\le u\),
so the common group gives the quotient
\(\theta\) of height \(d\). For \(U=R,V\) as in
\eqref{calc:274f}, put \(H_U=U-1-\det U\).
It suffices to establish \(w_F(C H_U)=1\) for the sign
and \(w_F(B H_U)=1\) for those tests, by the quotient
in \eqref{calc:273l} and the variation argument of \eqref{calc:274f}.
In the dihedral situation of \eqref{calc:279a} it suffices there
to use \(B\) and \(U=R\), by the signed ground theorem.
The already established comparisons at \(d>u\)
and above \(L_0\) need no change.

Take any totally ramified tame cubic \(J/F\). For either
virtual input \(B_0=C,B\) we have
\begin{equation}\label{calc:288b}
\fitmath{.86\linewidth}{w_J((B_0)_J H_{U_J})=w_F(B_0 H_U)^3.}
\end{equation}
Indeed all actual terms of \(B_0\) have slopes
strictly greater than \(u/2\). For \(W\) use \eqref{calc:276a}
with \(D_T(u/2)=u/2<d\). For the induced term,
\(u/2<i\le l\) and \(d>u/2\), so its restriction to
the corresponding higher group has no invariants.
The assertion for \(C\) follows directly from the
adjoint slopes. Thus induction and 4.9 with the tame
permutation minus three give \eqref{calc:288b}, with two-primary
ground value by 4.2, as in \eqref{calc:280a}. Also a tame change
of \(\theta_J\) is invisible in this formula, by 4.9
on \(EJ\) against the restricted \(H_U\), since
\(3d>3u/2\) and the low slopes are preserved at the
ramified quadratic step. This is why the principal-unit
assertion in \eqref{calc:287a} suffices.

By \eqref{calc:287a} applied separately to \(T,T'\) at \(\gamma\),
the virtual inputs over \(J\) therefore have exactly
the meaning required in the proofs of \eqref{calc:278a}, \eqref{calc:279a}
and \eqref{calc:285a}. For \(C\) the compact field is now \(EJ\).
For \(B\) the actual common-group label quotient differs
from \(\theta\circ N_{EJ/E}\) at most tamely. This is
also valid over the unramified degree-four extension
used in the scalar extraction. The odd quadratic \(R_J\)
stays wild-irreducible. The unramified induction \(V_J\)
has inducing height at most \(3q\). All positive slopes
and Swans, including \(i,d,L_0\), are multiplied by three.
For \(i\) use the smallest adjoint slope, also when a
primitive input becomes dihedral. Let
\(b'=(3u+1)/2,\qquad q'=\lfloor3m/4\rfloor .\)
Then \(4b'=6u+2<3m\), so \(b'\le q'\).
Moreover \(3d>q'\) when \(d>q\), and \(3q\le q'\).
Apply \eqref{calc:278d} over \(J\) to \(C\), to \(B\) for
\(d<i\), and to the endpoint \(d=L_0\) when present.
At \(d<i\) use the quotient over \(J\) in the
displacement estimate \eqref{calc:274d}. Equation \eqref{calc:288b} proves
the needed ground identities. This gives the sign and
both outer ranges.

For \(i\le d<L_0\), the first inequality in \eqref{calc:288a}
implies \(4b'<3(2i+d)\), so the two-coefficient
calculation of \eqref{calc:285a} over \(J\) gives the result.
For the second inequality we need only treat \(d>i\),
since at \(d=i\) it implies the first. Here \(T,T'\)
are dihedral as in \eqref{calc:279a}, and \(3u+b'<6d\) follows
from \(3u<4d\). Apply \eqref{calc:279b} over \(J\) and use \eqref{calc:288b}
for \(U=R\). This proves \eqref{calc:288a}.

Consequently the complete signed correspondence on
scalar orbits in \eqref{calc:286a} extends to
\begin{equation*}
\fitmath{.86\linewidth}{{\begin{array}{ll}
       m>4i,& u\le m-2i,\\
       m<4i,& 2u<3i .
 \end{array}}}
\end{equation*}
In particular every \(8u\le3m\) is covered, and every
primitive minimizing test is covered when \(2u<m\).
The bijection and passage to scalar translates are as in
Proposition~\ref{calcs:E3.11}, \eqref{calc:275b}. In the whole interval \(2u<m\)
the only remaining tests satisfy
\begin{equation}\label{calc:288d}
\fitmath{.86\linewidth}{{\begin{gathered}
  3i<m<4i,\qquad t_{\tau'}=m/2,\\
  i\le d=S(T,T')-m\le
             \min(2u-2i,\lfloor3u/4\rfloor)<L_0 .
 \end{gathered}}}
\end{equation}
The strict last inequality follows from \(2u<m\).
This leaves only the comparison of two lower characters
over \(P,E\) together with the term of height \(L_0\)
over \(P\).
\end{proof}

\begin{lemma}[Polynomial transfer to quadratic inputs]\label{calcs:E3.30}
Work at additive conductor ideal \(\pp\).
Let \(B=\sum_j\epsilon_j Z_j\), with signs
\(\epsilon_j=\pm1\). Each \(Z_j\) is a rank-two
dihedral parameter or split pair, with both slopes
\(s_j>q\), where \(q\) is a positive integer.
Let \(A\in F^\times\), and assume, over \(F\) and
arbitrarily large finite unramified extensions \(k/F\)
with trace characters,
\begin{equation}\label{calc:289a}
\fitmath{.86\linewidth}{w_k(B_k(\alpha-1))=\alpha(A)
                 \qquad(\Sw\alpha\le q).}
\end{equation}
Let \(U\) be a dihedral, wild-irreducible quadratic of
odd Swan and slope \(r<q\). Then
\begin{equation}\label{calc:289b}
\fitmath{.86\linewidth}{{w_F(B(U-1-\det U))=1.}}
\end{equation}
\end{lemma}
\begin{proof}
For \(Z_j\) use the full coefficient \(X_j\), field
or split label \(\Lambda_j\), and quadratic norm
\(N_j\) of \eqref{calc:281a} and \eqref{calc:283a}. Write \(G,\xi\) for the
odd coefficient and label of \(U\), with
\(p=\Tr G,\ n=NG\). Put
\begin{equation}\label{calc:289c}
\fitmath{.86\linewidth}{\begin{aligned}
     h&=\dim B,\qquad D=\prod_j N_j(X_j)^{\epsilon_j},
       \qquad C=AD,\\
     y_j&=\varpi^{-q}/X_j,\qquad
     P(z)=\prod_j N_j(1+zy_j)^{\epsilon_j},\\
     \Phi(f)&=\prod_j\Lambda_j(f(y_j))^{\epsilon_j}
               \qquad(f\in1+t\OO_F[[t]]) .
 \end{aligned}}
\end{equation}
All \(y_j\) have strictly positive order in every
component. The rational function \(P\) has a convergent
integral power series on the closed unit ball with
constant one. The map \(\Phi\) is a multiplicative
character and uses only principal units. For any
unramified \(k\), extend the quadratic algebras by
scalars and the labels on principal units by norm.
These are the actual restricted data needed in the
formulas. For an odd minimal input this is the
unramified lifting theorem, also after adding the
centre of a scalar twist and including its norm
pullback in the label. For a split pair or an induction
from an unramified quadratic it is the rank-one norm
law, retaining both embeddings if the latter splits.
The centre stays ordinary because higher norm terms
on the ordinary subgroup have order above the height.
In particular
\begin{equation}\label{calc:289d}
\fitmath{.86\linewidth}{\Phi_k(f)=\Phi(N_{k/F}f),}
\end{equation}
where the norm of a series is the product of its
coefficient conjugates.

\proofstep{1}{Linear factors}\hypertarget{proofstep:5717480}{} 

Take \(z\in\OO_k^\times,\ x=\varpi^{-q}z\).
Choose all scalar characters \(\alpha\) ordinary at
\(x\) on \(U_k^c,\ c=\lfloor q/2\rfloor+1\).
They exist by extension and have height \(q\).
By the standard variation in \eqref{calc:281a} one has
\begin{equation*}
\fitmath{.86\linewidth}{w_k(B_k(\alpha-1))
       =\psi_k(hx)\,\Phi_k(1+zt)^{-1}
                                  \alpha(DP(z))^{-1}.}
\end{equation*}
For each summand this uses the displacement \(X_j+x\).
For a scalar-dominant summand use the quotient at the
two scalar centres as in \eqref{calc:281a}, so its scalar label
remains in \(\Lambda_j\).
Varying \(\alpha\) by every character trivial on
\(U_k^c\) and comparing with \eqref{calc:289a} gives
\(CP(z)\in U_k^c\). In fact
\begin{equation}\label{calc:289f}
\fitmath{.86\linewidth}{CP(z)-1\in\pp^c\OO_F[[z]]}
\end{equation}
coefficientwise. First \(C\) is a unit. Clear the
denominator of \(P\), which is a unit on the ball.
The resulting polynomial is zero modulo
\(\pp^c\) on all residue units over a sufficiently
large unramified field. Interpolation at more distinct
residues than its degree has unit Vandermonde determinant.
Division by the denominator, of constant one, proves
\eqref{calc:289f}. The ordinary law therefore yields
\begin{equation}\label{calc:289g}
\fitmath{.86\linewidth}{\Phi_k(1+zt)=\psi_k(g(z)),\qquad
       g(z)=\varpi^{-q}z\big(h-(CP(z)-1)\big).}
\end{equation}
Only unit \(z\) will be needed here.

\proofstep{2}{Polynomial phases from power sums}\hypertarget{proofstep:5718984}{} 

For \(f\in1+t\OO_F[[t]]\) define \(S_a(f)\)
for \(a\ge1\) by
\begin{equation*}
\fitmath{.987\linewidth}{\frac{t f'(t)}{f(t)}
          =\sum_{a\ge1}(-1)^{a-1}S_a(f)t^a .}
\end{equation*}
These are integral polynomials in the coefficients
through degree \(a\), additive for multiplication of
series, with \(S_a(1+zt)=z^a\). Write
\(g(z)=\sum_{a\ge1} g_a z^a\) and put
\(\mathcal L(f)=\sum_a g_a S_a(f)\). The sum converges
since \(g_a\) tends to zero. It commutes with norm
in the sense that \(\mathcal L(N_{k/F} f)= \Tr_{k/F}\mathcal L_k(f)\).
We claim
\begin{equation}\label{calc:289h}
\fitmath{.86\linewidth}{\Phi(f)=\psi_F(\mathcal L(f))
           \qquad(f\in1+\varpi t\OO_F[[t]]).}
\end{equation}
Both characters depend on only finitely many
coefficients modulo a fixed power of \(\varpi\).
For \(\Phi\) this follows from \(v(y_j)>0\) and the
open kernels. For the other character it follows
from the integral polynomials and the convergence
of the coefficients of \(g\).

Work modulo \(t^{N+1}\) and \(\varpi^M\) large enough
for these two characters. Choose one available \(k\)
with more than \(N\) nonzero residues. By \eqref{calc:289d},
\eqref{calc:289g} the two characters agree on the norms of
\begin{equation*}
\fitmath{.987\linewidth}{\frac{1+(z+\varpi^a b)t}{1+zt},
       \qquad z\in\OO_k^\times,\quad b\in\OO_k,
                       \quad a\ge1.}
\end{equation*}
On grade \(a\) the increment of this norm, divided
by \(\varpi^a\), is the residue trace of
\(\bar b t/(1+\bar z t)\). As \(\bar z\) runs over
\(N\) distinct nonzero residues, the first \(N\)
coefficients of \(t/(1+\bar zt)\) form a Vandermonde
basis over the residue extension. The residue trace
is onto, hence the norms span the entire ground grade.
Successively cancel the grades \(1,\ldots,M-1\).
This proves \eqref{calc:289h}, even if the unramified degree
is even. No division by a residue characteristic or
by an extension degree occurs.

\proofstep{3}{The quadratic factor}\hypertarget{proofstep:5721023}{} 

We use \(f(t)=1+\varpi^q p\,t+\varpi^{2q} n\,t^2\).
Since \(r<q\) it belongs to the subgroup in \eqref{calc:289h}.
Its power sums are traces of the powers of
\(\varpi^q G\), so
\begin{equation*}
\fitmath{.987\linewidth}{\Phi(f)=\psi_F\!\left(hp-
              \Tr\big(G(CP(\varpi^qG)-1)\big)
                                  \right).}
\end{equation*}
The argument \(CP(\varpi^qG)\) lies in the ordinary
subgroup for \(\xi\) by \eqref{calc:289f}, since \(c>r/2\)
in ground units. Thus
\(\Phi(f)=\psi_F(hp)\,\xi(CP(\varpi^qG))^{-1}.\)
On the other hand the exact formula at the start of
the proof of \eqref{calc:283a}, multiplied with the indicated
signs, gives
\begin{equation*}
\fitmath{.987\linewidth}{\frac{w_F(BU)}{w_F(B)^2}
        =\psi_F(hp)\,\Phi(f)^{-1}
                       \xi(DP(\varpi^qG))^{-1}.}
\end{equation*}
Indeed \(f(y_j)=1+p/X_j+n/X_j^2\), and the other
label is evaluated at \(N_j(X_j+G)\). This is the
unequal-depth formula itself, valid at \(s_j>r\)
before the estimate \(4r<3s_j\) is used in \eqref{calc:283a}.
Both ramified inputs here are dihedral. For a split
higher pair multiply the two scalar formulas, and
for an unramified induction use step~(2) of
Proposition~\ref{calcs:A2.6}. The quotient is therefore \(\xi(A)=(\det U)(A)\).
Using \eqref{calc:289a} for \(\det U\) proves \eqref{calc:289b}.
\end{proof}

\begin{proposition}[Signed correspondence for \(2u<m\)]\label{calcs:E3.31}
On the even row with trivial unramified stabilizer and
\(s=2m,\ m>1\) odd, the two-sided comparison, preserving
determinant and all signed factors of ranks one and two,
holds on the scalar orbits in the following union:
\begin{equation}\label{calc:290a}
\fitmath{.86\linewidth}{{\qquad
       2u<m\qquad\text{or}\qquad
       m>4i,\quad u\le m-2i .
       \qquad}}
\end{equation}
Here \(2m+u\) is the least rank-two pair Swan. In the
first interval the quadratic tensor construction of
\eqref{calc:259c} for \(m<4i\) needs no sign correction.
\end{proposition}
\begin{proof}
Only \eqref{calc:288d} remains to be proved. In that interval
\(T=\Ind_{P/F}\chi,\ 3i<m<4i\).
Set \(L_0=m-2i\). The argument of \eqref{calc:279a} gives
\begin{equation}\label{calc:290b}
\fitmath{.86\linewidth}{\begin{aligned}
 B&=T(T')^\vee-\Ind_{E/F}\theta\\
  &=\Ind_{P/F}\lambda_1+
    \Ind_{P/F}\lambda_2-
    \Ind_{E/F}\theta,\qquad
  (\Sw\lambda_1,\Sw\lambda_2,
                 \Sw\theta)=(d,L_0,d).
 \end{aligned}}
\end{equation}
Indeed \(d<L_0\) forces the two lines in the
restriction to \(P\), including at \(d=i\).
They differ since the two heights differ, so \(T'\)
is induced from \(P\). Both quadratic fields have
break \(i\) by \eqref{calc:273g}. Every term of \eqref{calc:290b} has
all slopes at least \(i\). At \(d=i\) this follows
also by restriction to \(W_P^i\) or \(W_E^i\), where
neither inducing line is trivial. A reducible induction
has two scalar constituents with the same slope.
By the signed dihedral comparison and \eqref{calc:274b}--\eqref{calc:274c}
it suffices to prove \(w_F(B\mathcal W(R))=1\) as
in \eqref{calc:279b}.

Take a totally ramified tame cubic and, if necessary,
also an unramified cubic, with compositum \(J\) chosen
to make \(R_J\) dihedral. This is possible by the
imprimitivizing cubic argument of \eqref{calc:284a}. Thus
\(e(J/F)=3\) and \([J:F]=3\) or \(9\). Equation \eqref{calc:288b}
holds with exponent \([J:F]\) by the identical induction
argument. Put
\begin{equation*}
\fitmath{.987\linewidth}{Q=\lfloor 3m/4\rfloor,\qquad
               r=3u/2<Q<3i.}
\end{equation*}
Indeed \(6u+2<3m\) and \((3u+1)/2\) is integral.
The three restricted terms have slopes at least
\(3i>Q\). By \eqref{calc:287a} and unramified lifting the
compact coefficient for the two restricted tests
is still \(\gamma\). Replace the norm pullback of
\(\theta\) by the quotient of the two restricted
labels, writing \(B'\) for the resulting version of
\eqref{calc:290b} over \(J\). Their quotient discrepancy is tame,
so \(w_J(B'\mathcal W(R_J))=w_J(B_J\mathcal W(R_J))\)
as in \eqref{calc:288b}.

We verify \eqref{calc:289a} for \(B'\) with \(q=Q\).
Let \(\psi^\circ\) in \eqref{calc:274b} on \(EJ\) be the raw
trace additive character scaled by \(s_0\).
Every scalar twist of height at most \(Q\) leaves the
ordinary subgroup law unchanged since its determinant
increments have grade at least \(Q+1\). Hence \eqref{calc:274b},
the signed dihedral theorem and induction give
\begin{equation*}
\fitmath{.86\linewidth}{w_J(B'(\alpha-1))
              =\alpha\!\left(N_{EJ/J}(s_0/\gamma)\right).}
\end{equation*}
Indeed the scaling of the Tate variation from the raw
character contributes \(\alpha_{EJ}(s_0)\), while the
prefactor in \eqref{calc:274b} contributes \(\alpha_{EJ}(\gamma)^{-1}\).
The same identity with the same argument holds over
every unramified extension. The two lifts keep \(\gamma\),
the unramified label signs cancel in their quotient,
and the additive scaling is unchanged. The two inputs
remain ramified dihedral with distinct inducing lines,
since wild inertia is unchanged. Thus \eqref{calc:289b} applies
over \(J\) with \(U=R_J\). The result is one and the
odd-power descent proves \eqref{calc:279b}.

This proves \eqref{calc:290a} by \eqref{calc:288a}, Proposition~\ref{calcs:E3.11} and the scalar-orbit
argument of \eqref{calc:275b}. The proof used neither a quartic
base-change theorem nor an estimate dropping products of
the two lower terms. Their full label values appear
together in \(\Phi(f)\) of \eqref{calc:289c}.

Outside \eqref{calc:290a},
the remaining even row has
\begin{equation*}
\fitmath{.86\linewidth}{u>m/2,\qquad u>m-2i .}
\end{equation*}
The latter inequality is automatic for \(m<4i\).
For \(u<m\) the compact results \eqref{calc:258a}, \eqref{calc:263a}, \eqref{calc:267a},
\eqref{calc:269b}, Proposition~\ref{calc:270}, \eqref{calc:275a} are still available, but neither
the strict stability used in \eqref{calc:259b} nor the affine
twist law through all required heights in \eqref{calc:289a}
has been proved there in general.
\end{proof}

\section{Change of central character and the scalar discrepancy}\label{sec:group-E3.32}\runningguide{Part \thepart\quad\S\thesection\qquad Change of central character and the scalar discrepancy}

\subsection{Scalar twists and separation by minimizing tests}

\begin{proposition}[Scalar twists and the displaced central character]\label{calcs:E3.32}
Fix a minimizing test \((T,\tau_0)\) and its ordinary
presentation \((E,\gamma,\chi_E)\). Suppose that
\begin{equation}\label{eq:calculation-93}
 m/2<u<2i,\qquad r=(u-1)/2,\qquad a=(m+1)/2.
\end{equation}
For this test the construction \(Y=T\otimes R\), with \(R\)
of odd Swan conductor \(u\) over \(F\), is a bijection. On characters of height at most \(r\), scalar twisting defines a filtration-preserving group isomorphism \(\phi\) characterized by \(\tau_0\nu=\tau_{\phi(\nu)}\), with \(\phi(\nu)|_{F^\times}=\nu^2\). If \(D=\det R\), then \(w_F(Y\mu)=w_F(T\mu)w_F(TD\mu)\) for every scalar \(\mu\). The determinant and all signed standard twists of \(Y\) and \(\Pi\) agree if and only if \(\omega_\rho=\phi(D)\). The character map also satisfies the unramified compatibility \eqref{calc:291e}.
\end{proposition}
\begin{proof}
The inequalities in \eqref{eq:calculation-93} give
\(m<4i,\ r<i,\ 3r<m\) and \(u<m\). The multiplicity-space
argument for \eqref{calc:259c} proves bijectivity on the Weil
side, since it requires only \(u/2<i\) and is independent of
the bound \(2u<m\).
On the compact side use \(\rho\) over \(E\) from \eqref{calc:269b}.

\proofstep{1}{The character attached to a scalar twist}\hypertarget{proofstep:5728683}{} 

Write \(\mathcal X_r(M)\) for the characters of
\(M^\times\) of height at most \(r\), allowing arbitrary
unramified parts. There is a filtration-preserving
group isomorphism
\begin{equation}\label{calc:291b}
\fitmath{.86\linewidth}{{\qquad
  \phi:\mathcal X_r(F)\longrightarrow\mathcal X_r(E),\qquad
  \tau_0\nu=\tau_{\phi(\nu)},\quad
  \phi(\nu)|_{F^\times}=\nu^2 .
       \qquad}}
\end{equation}
Here the subscript changes the field label
at fixed coefficient. Up to \(q=\lfloor m/4\rfloor\)
it is \(\nu_E\). Above \(q\), at height \(d\le r\),
\(\Sw_E(\phi(\nu)/\nu_E)\le4d-m<d\).

Indeed the coefficient conjugation and commutator
proof of \eqref{calc:274d} applies at \(d>q\), using \(3d<m\)
and \(d<i\). At lower height the determinant on the
ordinary subgroup contributes one. This gives the
asserted estimates, since the norm pullback preserves
height below \(l\ge i\). Central restriction gives
the square. The label is uniquely determined by the
representation at fixed coefficient: the central
character and the standard twists give the label at
all \(\gamma+C\) by \eqref{calc:258a} and the untwisted value,
using \(C\) of arbitrary negative order. Integral
\(C\) changes \(\gamma\) only by \(U_E^m\), where
the quotient of labels is trivial.

For multiplicativity start with any previous label
change \(\lambda\) of height at most \(r\).
The shear in \eqref{calc:274d} has difference from the identity
of chain grade \(m-2d>r\). Hence on every field
multiplier the multiplicative commutator has grade
at least \(m-2d>r\). It belongs to the common extended
group by the conjugation calculation there. The
character with field part \(\lambda\) and trivial
ordinary part is one on this intersection: writing
an element as a field multiplier times an ordinary
unit shows that the multiplier also has relative
grade \(>r\), since \(a>r\).
Thus the same change \(\phi(\nu)\) occurs starting
at every \(\lambda\), proving multiplicativity.
On the successive positive grades the map agrees
with the norm pullback by the strict gain above.
On tame and unramified characters it is the norm
pullback, an isomorphism there since \(E/F\) is
totally ramified of degree two with odd residue
unit order. Equivalently the norm is bijective
on the truncated multiplicative groups through
each grade below \(l\), as in \eqref{calc:273h}. This proves
\eqref{calc:291b}.

\proofstep{2}{Arithmetic standard factors}\hypertarget{proofstep:5731127}{} 

Put \(D=\det R\). For every scalar twist \(\mu\),
\begin{equation}\label{calc:291c}
\fitmath{.86\linewidth}{{\qquad w_F(Y\mu)=w_F(T\mu)w_F(TD\mu).\qquad}}
\end{equation}
This is a stability argument after quadratic induction.
For dihedral \(T=\Ind_{P/F}\chi\) of
least break \(i\), the inducing character \(\chi\mu_P\)
has height \(\max(m,2\Sw\mu)-i\),
at least \(m-i\ge2i>u\). Indeed the two possible
dominant heights have different parity when the
scalar height exceeds \(i\), and otherwise its
restriction has height at most \(i\). The restriction
of \(R\) to \(P\) has slope \(u/2<i\). Apply 4.6
on \(P\) to \(R_P-1-D_P\) and induce in virtual
dimension zero. For primitive \(T\), use its
imprimitivizing tame cubic first with all positive
slopes scaled by the ramification index. The inducing
break is the scaled \(i\). Induction and 4.9 against
the tame permutation minus three give the cube of
the ground correction since \(u/2<m/2\). It is
two-primary by 4.2, as in \eqref{calc:280a}. This proves \eqref{calc:291c}.

The determinant and all signed standard twists
of \(Y\) and \(\Pi\) agree exactly when
\begin{equation}\label{calc:291d}
\fitmath{.86\linewidth}{{\omega_\rho=\phi(D).}}
\end{equation}
Indeed \eqref{calc:258a}, the same formula for the changed
quadratic label and \eqref{calc:291b} give the assertion in
one direction, with the standard Swans from the common
depth. Conversely the determinant fixes the restriction
to \(F^\times\), and standard twists give equality
at every \(\gamma+C\) as above. This determines the
character. The marked test already determines all
rank-two conductors by \eqref{calc:249b}.

\proofstep{3}{Unramified compatibility needed for descent}\hypertarget{proofstep:5732871}{} 

For the unramified quadratic \(K/F\) let \(\phi_K\)
be \eqref{calc:291b} at the true lift of \(\tau_0\).
The least adjoint slope is unchanged. For every
\(\beta\in\mathcal X_r(K)\) one has
\begin{equation}\label{calc:291e}
\fitmath{.86\linewidth}{\phi_K(\beta)|_{E^\times}
                          =\phi(\beta|_{F^\times}).}
\end{equation}
Write \(D_1=\beta|_{F^\times}\) and
\(V=\Ind_{K/F}\beta\). All slopes of \(V\)
are at most \(r\), so the proof of \eqref{calc:291c} also gives
\(w_F((T\mu)\mathcal W(V))=1\) for all \(\mu\).
Inducing the varying ratio and cancelling the unramified
sign at equal Swans gives
\begin{equation*}
\fitmath{.987\linewidth}{\frac{w_K(T_K\mu_K\beta)}{w_K(T_K\mu_K)}
               =\frac{w_F(T\mu D_1)}{w_F(T\mu)} .}
\end{equation*}
Here \(\det V\) is \(D_1\) times the unramified sign.
By \eqref{calc:258a} the two sides are inverse values of
\(\phi_K(\beta)\) and \(\phi(D_1)\) at \(\gamma+C\),
using the same ordinary centre \(C\) of \(\mu\)
and its norm pullback. The central restrictions
already agree, so the preceding determination proves
\eqref{calc:291e}.
\end{proof}

\begin{proposition}[Tests determined by the central character]\label{calcs:E3.33}
Assume \eqref{eq:calculation-93} and \eqref{calc:291d}. Then the signed rank-two
comparison follows for every test of different depth
and every test with
\begin{equation}\label{calc:292a}
\fitmath{.86\linewidth}{d=S(T,T')-m>u.}
\end{equation}
In particular the conclusion is independent of the
choice of \(\rho\) within that central character.
Here \(T'\) is the rank-two irreducible test paired
contragrediently, \(W=T(T')^\vee\), and the test of
different depth automatically has \(d\ge m>u\).
\end{proposition}
\begin{proof}
\proofstep{1}{Arithmetic vanishing}\hypertarget{proofstep:5734663}{} 

For \(U=R\) and \(U=V=\Ind_{K/F}\beta\)
with \(\Sw_K\beta\le r\), we claim
\begin{equation}\label{calc:292b}
\fitmath{.86\linewidth}{w_F(W\mathcal W(U))=1.}
\end{equation}
All slopes of \(W\) exceed \(u/2\) by \eqref{calc:276a}, since
\(D_T(u/2)=u/2<d\). Thus the odd tame reduction of
\eqref{calc:280a} is available. Make \(T\) dihedral if necessary, and at equal
depth simultaneously make \(T'\) and \(R\) dihedral
as in \eqref{calc:284a}, scaling all positive indices by the
ramification index. The low input retains its slope or upper
bound. We use \(T=\Ind_{P/F}\chi\) on
this base and write \(Z=\chi(T'|_{W_P})^\vee\).
Induction reduces \eqref{calc:292b} to \(Z\) against
\(\mathcal W(U_P)\).

At different depths all slopes of \(Z\) are
\(\max(m,2t_{\tau'})-i\ge m-i>u\), by quadratic
restriction. Thus 4.6 suffices. At equal depth put
\(L_0=m-2i\). For \(d<L_0\) both heights \(d,L_0\)
exceed \(u\). For \(d\ge L_0\) both slopes are
\(s=(d+L_0)/2\), by \eqref{calc:271a}, \eqref{eq:calculation-92}. Again 4.6 suffices
if \(s>u\).

Suppose then \(s\le u\). Since \(L_0\ge i>u/2\),
we have \(s>3u/4\). The determinant ratio
\(\det T/\det T'\) has height at most \(d/2\)
before scaling, by the common label or the two
ordinary laws in \eqref{calc:281b}. This bound scales under the
tame step. By quadratic restriction and the identity
\(\det Z=(\chi/\chi^\sigma)(\det T/\det T')_P\)
we get
\(\Sw_P\det Z\le\max(L_0,d-i).\)
Indeed if \(d/2\le i\) the restriction has height
at most \(i\), and otherwise its height is bounded
by \(d-i\). This allows \(d\ge2i\), which was not
needed in \eqref{calc:281a}. The full coefficient \(X\) for \(Z\)
therefore satisfies
\begin{equation}\label{calc:292c}
\fitmath{.86\linewidth}{v_P\tr(X^{-1})
            \ge 2s-\max(L_0,d-i)
            =\min(d,m-i)>u .}
\end{equation}
Here the trace of \(X\) is a determinant centre above
\(s/2<i\), as in \eqref{calc:281b}. Now \(Z\) is split or dihedral, and the odd low
input remains dihedral over \(P\) since its slope
is below \(i\). Apply \eqref{calc:283a}, whose strict bound
holds since \(3s>2u\). Its first coefficient has
order \(>u\) by \eqref{calc:292c}, and its second has order
\(\ge2s>3u/2\). The input norms have order
\(\ge-u\), and their traces have order \(\ge-u/2\).
Thus the normalized variation and both additive
terms are trivial. For a tame unramified induction
use 4.6 directly. This proves \eqref{calc:292b}.

\proofstep{2}{Descent of the two quadratic factors}\hypertarget{proofstep:5737191}{} 

Write \(J(D),J(1)\) for the two arithmetic pair roots
with first input \(T D,T\), respectively, and use \(J_N(\lambda)\) for the
compact pair with field label changed by \(\lambda\).
Put \(\lambda=\phi(D)=\omega_\rho\). The arithmetic
answer is \(J(1)J(D)\) by \eqref{calc:292b}. The compact answer
is \(J_N(1)J_N(\lambda)\). This is \eqref{calc:275a} at different
depths and \eqref{calc:270b}, \eqref{calc:270e} outside the common ordinary
group. In the common group use \eqref{calc:267a} with the
inverse of the test representation's label change, then 4.6
against the height-\(d\) character and the common
Tate formula, giving the same product.

For unramified inducing tests the signed individual
comparisons are already available. Otherwise use
\(J(1)^2=J_N(1)^2\) and compare the variations.
Extend \(D\) to \(\beta\) on \(K^\times\) of the
same height. The first label changes over \(EK\)
by \(\widetilde\lambda=\phi_K(\beta)\), restricting
to \(\lambda\) by \eqref{calc:291e}. By \eqref{calc:274f} and \eqref{calc:292b}
for \(V\), the arithmetic variation over \(K\)
equals \(J(D)/J(1)\). The signed pair theorem over
\(K\) identifies this with the compact variation
there. At different depths the norm endpoint
calculation of \eqref{calc:274a} gives exactly
\(J_N(\lambda)/J_N(1)\), since the endpoint is a
ground field element. At equal depth use the lifted midpoint as in \eqref{calc:272a}, or the true norm
pullback of the common label quotient. Both Tate
variations are ordinary since \(2r<d\), and the
lifted answer descends by restriction of
\(\widetilde\lambda\) at the same element of
\(E^\times\). Hence both products coincide.
The pair Swans agree by \eqref{calc:249b} and the Euler
factors are one. This proves \eqref{calc:292a}.
\end{proof}

\begin{lemma}[The size of a determinant fiber]\label{calcs:E3.34}
Over a dyadic field \(M\) with residue cardinality
\(Q\), let \(u=2r+1\), \(c=\lfloor u/4\rfloor\),
and prescribe any central character of height at
most \(r\). The number of odd quadratic supercuspidal
classes of Swan \(u\) with this central character is
\begin{equation}\label{calc:293a}
\fitmath{.86\linewidth}{2(Q-1)Q^r .}
\end{equation}
\end{lemma}
\begin{proof}
To see this, put \(j=r+1\). The norm \(n\) of the compact coefficient has order \(-u\), with its class
modulo \(U_M^{c+1}\) read from the standard variations
at heights at most \(c\), by \eqref{calc:258a}. The coefficient
trace is fixed modulo \(\pp_M^{-c}\) by
the central character on \(U_M^{c+1}\). For each of
the \((Q-1)Q^c\) norm classes take a representative
and any such trace of order at least \(-r\).
The polynomial with that trace and norm has both
roots of order \(-u/2\), hence gives a ramified
quadratic field \(L\). The ordinary law on \(U_L^j\)
and the central character agree on the intersection
\(U_M^{c+1}\), so their product extends to \(L^\times\).
The number of extensions is
\([L^\times:M^\times U_L^j]=2Q^{\lfloor j/2\rfloor}.\)
The corresponding extended types give distinct classes
by the fixed-coefficient determination in \eqref{calc:291b}.
Every class has such a presentation by the companion
comparison of \eqref{calc:287b}, applied here with \(u,j,c\)
in place of \(M,a',q'\). This proves \eqref{calc:293a} since
\(c+\lfloor j/2\rfloor=r\).

It follows that in the range \eqref{eq:calculation-93}, for fixed \(D=\det R\)
and \(\omega_\rho=\phi(D)\), the two finite sets
have the same size. Indeed \(E/F\) is totally ramified
and local rank two identifies the Weil set with
the corresponding quadratic classes. For each element
on either side every member of the other set gives
all the comparisons of Propositions~\ref{calcs:E3.32} and~\ref{calcs:E3.33}. There is a
further canonical matching of their coefficient norm
classes. Put \(A=\Ad^0 T\), and use the
sign convention that a scalar \(\nu\) tests against
\((T\nu^{-1})^\vee\). For
$\Sw\nu\le c$, the compact and arithmetic ratios to their
values at $\nu=1$ are, respectively
\begin{equation}\label{calc:293b}
\fitmath{.86\linewidth}{\nu(N_{E/F}(\gamma^2 n_\rho))^{-1},\qquad
 \nu(b_R)^{-1},}
\end{equation}
with \(n_\rho\) the coefficient norm at \(\psi_E^\circ\)
and \(v_F b_R=-2m-u\). The first assertion follows
from \eqref{calc:263a}, since \(c\le\lfloor m/4\rfloor\) and
\(\phi(\nu)=\nu_E\). The other is ordinary variation
on \((1+A)R\), whose smallest slope is \(u/2>2c\).
Explicitly the variation on \(R\) evaluates inversely
at its coefficient norm \(n_R\). For the other term
write \(A\) as the sum of monomial terms in \eqref{calc:273a}.
Over each inducing field the corresponding character
\(\lambda\) has height \(H>u/2\) in ground units.
At the normalized character let \(c_\lambda\) be
its centre, \(G_0\) the coefficient of the restricted
\(R\). The variation of \(\lambda R\) at the pulled
back low character evaluates inversely at
\(N(c_\lambda+G_0)\), with the norm in the low
quadratic algebra. Indeed the upper scalar formula
of \eqref{calc:258a} can use the unchanged centre \(c_\lambda\)
since \(c<H/2\), and the Tate square contributes
the inverse evaluation at \(c_\lambda^2\).
Changing the additive scaling and inducing preserve
the evaluation form. The valuation of \(b_R\)
follows by unramified variation at the pair Swan.

For fixed \(D\), the contribution of \(AR\) in \eqref{calc:293b}
will be independent of the next digit of \(n_R\)
when the preceding digits are fixed. We prove this
precisely below, together with the separation of the
whole minimizing family.
\end{proof}

\begin{proposition}[Separation by signed minimizing tests]\label{calcs:E3.35}
In the range \eqref{eq:calculation-93}, signed minimizing tests separate the arithmetic classes with fixed determinant \(D\), and separate the compact classes with central character \(\phi(D)\). This separation does not by itself establish that the two sets of minimizing responses coincide.
\end{proposition}
\begin{proof}
\proofstep{1}{A gain of one grade in comparing higher twists}\hypertarget{proofstep:5743338}{} 

Let \(R_1,R_2\) have the same determinant and odd
Swan \(u=2r+1\) on a dyadic field. Write
\(L(\nu)=w(R_1\nu)/w(R_2\nu).\)
For an integer \(-1\le b<r\), suppose \(L(\nu)=L(1)\)
at all heights through \(b\), taking the hypothesis
as empty for \(b=-1\). Then every character \(\lambda\)
of height \(H>u/2\) satisfies
\begin{equation}\label{calc:294a}
\fitmath{.86\linewidth}{\frac{L(\lambda\nu)}{L(\lambda)}=1
                  \qquad(\Sw\nu\le b+1).}
\end{equation}
If the hypothesis holds through \(r\), then
\(L(\lambda)=1\) for every such \(\lambda\).

For \(b<c=\lfloor u/4\rfloor\), use coefficients
\(G_1,G_2\) with norms \(n_1,n_2\), traces \(p_1,p_2\).
We have \(v(n_1/n_2-1)\ge b+1\) by ordinary low
variation (automatic at \(b=-1\)), and
\(v(p_1-p_2)\ge-c\) by the determinant. For a centre
\(z\) of \(\lambda\) the ratio of variations is the
inverse evaluation of \(\nu\) on
\begin{equation*}
\fitmath{.987\linewidth}{\frac{z^2+p_1z+n_1}{z^2+p_2z+n_2}.}
\end{equation*}
This is the upper variation used in \eqref{calc:293b}.
The norm difference gains \(2H-u>0\) beyond
\(b+1\), and the trace difference has relative
order at least \(H-c>c\), proving \eqref{calc:294a}.

For \(b\ge c\) use the same coefficient \(G\) by
\eqref{calc:293a}, with field labels of quotient \(\vartheta\)
trivial on scalars. The lower variation gives
\(\vartheta(1+x/G)=1 \qquad(vx\ge-b).\)
This follows for negative orders by choosing the
scalar centre \(x\) at that height, and for integral
\(x\) by the common ordinary law. Consequently
\(\vartheta\) is trivial on the field units of grade
\(u-2b\), by expanding in \(1,1/G\) as in \eqref{calc:287a}.
For a centre \(y\) of \(\nu\) take \(z+y\) as centre
of \(\lambda\nu\), where \(z\) is the centre of
\(\lambda\). The upper formula shows that the ratio
of \(L\)'s is the inverse value of \(\vartheta\) at
\begin{equation*}
\fitmath{.987\linewidth}{\frac{1+G/(z+y)}{1+G/z}.}
\end{equation*}
Its increment has quadratic order at least
\(4H-u-2(b+1)\ge u-2b\) since \(2H\ge u+1\).
For a tame twist one can take \(y=0\). At \(b=r\)
the two labels agree on all principal units, so the
same upper formula gives \(L(\lambda)=1\) itself
by evaluation at \(1+G/z\). This proves the claim.

\proofstep{2}{Adjoint terms}\hypertarget{proofstep:5745634}{} 

We use \(A=\Ad^0 T\) from \eqref{calc:293a} and put
\(L_A(\nu)=w(AR_1\nu)/w(AR_2\nu)\).
Then under the same hypothesis
\begin{equation}\label{calc:294b}
\fitmath{.86\linewidth}{L_A(\nu)=L_A(1)
                 \qquad(\Sw\nu\le b+1),}
\end{equation}
and \(L_A(1)=1\) under the hypothesis through \(r\).

In the induced case apply \eqref{calc:294a} to \(\kappa_P\)
of height \(i>u/2\). For the second term in the
adjoint use \(R_{j,P}\), which are wild-irreducible
of unchanged Swan \(u\) because \(u/2<i\). Every
scalar on \(P\) of height at most \(r\) descends at
the same height. For the normalized trace character
the ratio on \(P\) at \(\nu_P\) is
\(L(\nu)L(\kappa_P\nu).\)
The additive scaling cancels by the common determinant.
This ratio is constant through \(b\), and \eqref{calc:294a}
on \(P\) for the character of height \(m-2i\ge i\)
gives \eqref{calc:294b} by induction. At \(b=r\) apply the
final assertion of \eqref{calc:294a} in both steps.

For primitive \(T\) use \(A=\Ind_{J/F}\lambda\)
with tame cubic \(J\), and measure all orders in
ground units. The coefficient \(G_j\) persists by
\eqref{calc:287a} or unramified lifting. If \(b<c\), use the
same displayed quotient at \(z\) on \(J\), with
\(H=i>u/2\). Both relative orders are strictly
above \(b+1\) as before, so the pulled-back twist
is trivial there. For \(b\ge c\) the quotient of
the two lifted labels is trivial on principal
units of quadratic order at least \(u-2b\) in
ground units. This follows by norm pullback, by
the ordinary valuation bound for the norm of a
principal unit. The increment of the upper quotient
has order at least \(4i-u-2(b+1)\). Here
\(i=m/3\) can be fractional. This order is strictly
greater than \(u-2b-2\), so its norm has integral
quadratic order at least \(u-2b-1\). This last
grade is even and positive, hence represented by
ground scalar units modulo the next grade. The
quotient of the two original labels is trivial on
those scalars and on that next grade. This proves
\eqref{calc:294b} also in the fractional case. At \(b=r\)
the principal-unit quotient is trivial from the
outset. Induction of the ratios has no surviving
constant.

\proofstep{3}{Minimizing responses and norm classes}\hypertarget{proofstep:5747849}{} 

The normalized arithmetic minimizing responses are
the functions
\begin{equation*}
\fitmath{.987\linewidth}{\nu\longmapsto
        \frac{w_F((1+A)R\nu)}{w_F((1+A)R)},
              \qquad \Sw\nu\le r .}
\end{equation*}
Equality of two such functions through height \(b\)
is equivalent to constancy of \(L\) through \(b\).
Indeed the ratio of the functions is
\(L(\nu)L_A(\nu)/(L(1)L_A(1))\). Starting at
\(b=-1\), \eqref{calc:294b} removes \(L_A\) one grade farther
each time. The converse follows from the same
estimate.

In particular \(n_R\bmod U_F^{c+1}\mapsto b_R\bmod U_F^{c+1}\) in \eqref{calc:293b} is a bijection.
Equality of the two norm classes is equivalent
to constancy of \(L\) through \(c\), hence to
equality of the two \(b_R\) classes. Both shells
have \((Q-1)Q^c\) elements after quotienting, and
every norm class occurs by \eqref{calc:293a}. The norm from
\(E\) detects these unit grades bijectively since
\(c<i\le l\), so \eqref{calc:293b} matches the two norm classes
uniquely in either direction.

Finally if the unnormalized minimizing values
all agree, we have constancy through \(r\), so
\(L_A(1)=1\). The value at one gives \(L(1)=1\),
and Proposition~\ref{calcs:E2.8} gives \(R_1\simeq R_2\). This proves
separation on the arithmetic side. On the compact side,
separation follows from \eqref{calc:263a}, Proposition~\ref{calcs:E2.8},
\eqref{calc:269b} and surjectivity of \eqref{calc:291b}. Each set has the same
finite size by \eqref{calc:293a}. To obtain a bijection matching
these tests it therefore suffices to realize the
arithmetic minimizing values by a compact \(\rho\)
in \eqref{calc:291d} for every \(R\), or to prove the reverse
inclusion. The equality of cardinalities and the
two separation statements by themselves do not
establish that inclusion.
\end{proof}

\subsection{Change of central character and multiplicativity}

\begin{proposition}[A character criterion for matching the minimum]\label{calcs:E3.36}
Assume \eqref{eq:calculation-93} and retain the notation of
Proposition~\ref{calcs:E3.32}. For \(R\) of Swan conductor \(u\),
choose the reference representation \(\rho_0\) as below and
define \(f_R\) by \eqref{calc:295a}. A compact class matches the determinant, every signed standard twist, and every minimizing value of the arithmetic class if and only if the normalized response \(f_R\) is a character of \(U_L^1/(U_E^1U_L^{r+1})\), under the centre parametrization \eqref{calc:295c}. Equivalently, it satisfies \eqref{calc:295b}. When it exists, the class is unique and satisfies the additional comparisons in \eqref{calc:292a}. No further sign condition at the identity is required.
\end{proposition}
\begin{proof}
For \(R\) of Swan \(u=2r+1\) put \(D=\det R\),
\(\omega=\phi(D)\), \(c=\lfloor u/4\rfloor=\lfloor r/2\rfloor\).
We use \eqref{calc:293b} to prescribe the coefficient norm class
over \(E\) and the central character \(\omega\) to
prescribe the trace class. Choose any actual quadratic
coefficient \(G\) and a reference label as in \eqref{calc:293a}
over \(E\), and let \(\rho_0\) be the resulting
supercuspidal. Write \(L=E[G]\), \(p=\Tr G\),
\(n=NG\). Define for \(\nu\in\mathcal X_r(F)\)
\begin{equation}\label{calc:295a}
\fitmath{.86\linewidth}{\begin{aligned}
   \lambda_\nu&=\phi(\nu),\qquad
   \lambda_\nu(1+z)=\psi_E^\circ(x_\nu z)
                              \quad(v_Ez\ge c+1),\\
   F_R(\nu)&=
    \frac{w_F((1+\Ad^0T)R\nu)}
         {(\omega\lambda_\nu^2)(\gamma)^{-1}
                                w_E(\rho_0\lambda_\nu,\psi_E^\circ)},\\
   f_R(\nu)&=F_R(\nu)/F_R(1).
 \end{aligned}}
\end{equation}
Here \(x_\nu\) belongs to \(\pp_E^{-r}/ \pp_E^{-c}\) by trace duality on the indicated
additive subgroup. These are all the possible classes,
by \eqref{calc:291b} and extension of characters. By \eqref{calc:293b}
\(f_R=1\) on \(\mathcal X_c(F)\).

To express the character condition in terms of the centres,
take \(\nu,\eta,\zeta\) such that
\[
 x_\zeta\equiv
        \frac{x_\nu+x_\eta+(p/n)x_\nu x_\eta}
             {1-x_\nu x_\eta/n}
                         \pmod{\pp_E^{-c}}.
\]
We must show that the necessary and sufficient condition is
\begin{equation}\label{calc:295b}
\fitmath{.86\linewidth}{f_R(\nu) f_R(\eta)=f_R(\zeta)}
\end{equation}
for every such triple.

\proofstep{1}{Quotient law and sufficiency}\hypertarget{proofstep:5752419}{} 

We use the group \(H=U_L^1/(U_E^1 U_L^{r+1})\).
The bijection
\begin{equation}\label{calc:295c}
\fitmath{.86\linewidth}{\pp_E^{-r}/\pp_E^{-c}\longrightarrow H,\qquad
                  x\longmapsto [1+x/G]}
\end{equation}
carries the law in \eqref{calc:295b} to multiplication. In fact
\(v_L(x/G)\ge1\) and a change of representative
gains order at least \(u-2c\ge r+1\). An element
of \(U_L^1\) is a scalar principal unit times such
an expression by the basis \(1,1/G\) and parity.
The two cardinalities agree by the unit computation
of \eqref{calc:293a}, since \(r-c=\lfloor(r+1)/2\rfloor\).
Multiplying the two expressions gives the displayed
law by \(G^{-2}=(p/n)G^{-1}-1/n\); its denominator
is a principal unit.

Every solution must have the same norm class as
\(\rho_0\) by \eqref{calc:293b}, hence has the same coefficient
presentation by \eqref{calc:293a}. Its field label differs by
a character \(\vartheta\) trivial on \(E^\times\)
and on \(U_L^{r+1}\). In the ratio to the reference
response, divided by the ratio at one, the standard
formula for the odd quadratic gives
\begin{equation}\label{calc:295d}
\fitmath{.86\linewidth}{\vartheta(1+x_\nu/G)^{-1}.}
\end{equation}
Indeed any true midpoint centre for \(\lambda_\nu\)
has this class in \eqref{calc:295c}. For height \(\le c\)
the class is trivial. This proves necessity.

Conversely \eqref{calc:295b} makes \(f_R\) a character of \(H\).
It is constant on each fiber in \eqref{calc:295c}, by taking
\(\eta=1\) and allowing every permitted \(\zeta\).
Take its inverse for \(\vartheta\) on \(H\), and
extend trivially on \(E^\times\). This prescribes the
character on all units since residue representatives
are ground scalars for \(L/E\). There are exactly
two extensions to \(L^\times\) trivial on \(E^\times\),
differing by the unramified sign. By \eqref{calc:295d} either
choice matches all ratios. Here the test indexed by
\(\nu\) is \((T\nu^{-1})^\vee\), so the compact
factor in \eqref{calc:295a} is exactly \eqref{calc:263a} by \eqref{calc:291b}.

It remains to compare the constant quotient at one.
We use \(\nu=D^{-1}\) as a second evaluation. On the
arithmetic side the two inputs are dual, since
\(R D^{-1}=R^\vee\) and \(1+\Ad^0T\)
is self-dual with trivial determinant. Their product
of roots is \(D(-1)^4=1\). On the compact side
\(\lambda_\nu=\omega^{-1}\), so the two factors at
\(\gamma\) cancel. The two quadratic inputs are dual
with product of roots \(\omega(-1)=D(-1)^2=1\).
The constant quotient therefore has square one.
Changing the extension of \(\vartheta\) changes every
quadratic root by \(-1\), since the Swan is \(u\)
odd and \(\psi_E^\circ\) is normalized. This chooses
the unique matching extension.

\proofstep{2}{The dependence on the centre}\hypertarget{proofstep:5755181}{} 

There is an explicit test for the part of \eqref{calc:295b}
where \(x_\eta=0\). For \(R\nu\) form \(b_{R\nu}\)
as in \eqref{calc:293b} with the same \(T,\gamma\). The
condition that \(f_R\) descend to the centre classes
is exactly
\begin{equation}\label{calc:295e}
\fitmath{.86\linewidth}{b_{R\nu}\equiv N_{E/F}\!\big(\gamma^2(n+p x_\nu+x_\nu^2)\big)
                         \pmod{U_F^{c+1}}}
\end{equation}
for every \(\nu\), with multiplicative congruence.
Indeed the centre fibers are cosets of
\(\mathcal X_c(F)\). Varying within a fiber applies
\eqref{calc:293b} to \(R\nu\) on the arithmetic side and to
\(\rho_0\lambda_\nu\) on the compact side. A true
coefficient of the latter is \(G+x\) for a midpoint
centre \(x\) of \(\lambda_\nu\), by the lower determinant
twist at odd Swan. Replacing \(x\) by \(x_\nu\)
preserves the norm class since the change of the
coefficient has relative quadratic order at least
\(u-2c\ge 2c+1\). Its norm changes in relative
order at least \(c+1\). The inverse evaluations at
all these low twists are equal exactly under \eqref{calc:295e}.

We next establish \eqref{calc:295b}, including \eqref{calc:295e} away
from the zero class. A proof for all \(R\) would
give equality of the sets of minimizing values by
\eqref{calc:293a}, Proposition~\ref{calcs:E3.35}. The nonminimizing tests of excess
\(r<d\le u\) would still require comparison.
\end{proof}

\begin{lemma}[Change of centre on the inducing field]\label{calcs:E3.37}
Assume \eqref{eq:calculation-93} and let \(T=\Ind_{P/F}\chi\) have least break \(i\), including \(3i=m\). With the ordinary normalizations and additive isometry \(\ell\) of the inducing and compact fields used below, a centre \(x\) of \(\nu_P\) and the corresponding centre \(x_\nu\) of \(\phi(\nu)\) satisfy
\begin{equation}\label{calc:296a}
 x_\nu\equiv\ell(x+x^2/H)\pmod{\pp_E^{-c}},
\end{equation}
where \(c=\lfloor(u-1)/4\rfloor\) and \(H\) is the ordinary centre of \(\chi/\chi^\sigma\) in the normalized additive character.
\end{lemma}
\begin{proof}
Put \(r=(u-1)/2,\ c=\lfloor r/2\rfloor,\ q=\lfloor m/4\rfloor\),
\(a=(m+1)/2,\ L_0=m-2i\). Thus \(r<i\le L_0\),
\(m>3r\) and \(c<i/2\). Choose a true midpoint centre \(B\)
of \(\chi\) for the raw trace character and set
\begin{equation*}
\fitmath{.987\linewidth}{\begin{gathered}
  z_P=\varpi^a B,\qquad z_E=\varpi^a\gamma,\\
  s_M=z_M/(z_M-z_M^\sigma),\quad
  \psi_M^\circ=\psi_F\Tr_{M/F}(s_M\,\cdot)
        \qquad(M=P,E),\\
  H=(B-B^\sigma)/s_P=B/s_P^2,\qquad
               \eta=\chi/\chi^\sigma .
 \end{gathered}}
\end{equation*}
The centre \(H\) has order \(-L_0\) and is ordinary
for \(\eta\) at \(\psi_P^\circ\) on grades \(>L_0/2\).
Indeed the increment in \((1+t)/(1+t^\sigma)\)
gains \(i\), reaching the ordinary subgroup of \(\chi\),
and the denominator error has grade at least
\(2v_Pt+i>m-i\), as in \eqref{calc:260a}.

Write \(\ell:P\to E\) for the affine substitution
\(z_P\mapsto z_E\). For \(\nu\in\mathcal X_r(F)\)
let \(x\) be the centre of \(\nu_P\) on \(U_P^{c+1}\)
and \(x_\nu\) that of \(\phi(\nu)\) on \(U_E^{c+1}\).

\proofstep{1}{Precision of the affine substitution}\hypertarget{proofstep:5758639}{} 

Put \(p_A=\Tr B,\ p_N=\Tr\gamma\),
and choose an ordinary ground centre \(k\) of \(\kappa_P\).
By \eqref{calc:103c} and the central character,
\begin{equation}\label{calc:296b}
\fitmath{.86\linewidth}{N\gamma/NB\in U_F^{q+1},\qquad
    p_N-p_A\equiv k\pmod{\pp_F^{-q}} .}
\end{equation}
For the second comparison restrict to \(U_F^{q+1}\).
The arithmetic label is ordinary there since
\(2(q+1)>(m-i)/2\), and the compact label is
ordinary since \(2(q+1)\ge a\). Also \(q+1>i/2\).
The difference of their central characters is
\(\kappa_P\). This gives the stated sharper trace
form of \eqref{calc:103c}.

In particular if \(\tau_M=\Tr z_M\) and
\(\lambda_M=Nz_M\), the trace difference has ground
order \(\ge a-i=(L_0+1)/2\), and the relative norm
difference has order \(\ge q+1\). Thus \(\ell\) is an
additive isometry, and is multiplicative up to relative
quadratic grade \(\ge\min(L_0,2q+2)>c\).
Only \(z_M^2=\tau_M z_M-\lambda_M\) has to be checked,
by the opposite parities in the affine basis. For the
same reason \(N_E(\ell v)/N_P(v)\) is one modulo
ground grade \(c+1\) for every nonzero \(v\in P\):
in \(v_0^2+\tau_M v_0v_1+\lambda_M v_1^2\) the
mixed coefficient has \(v_F(v_0v_1)\ge v_Pv\).
The normalized additive characters agree under
\(\ell\) on orders at least \(-c\), since their
arguments there are \(v_0+\tau_M v_1\).
In particular a centre of order \(\ge-r\) can be
moved under \(\ell\) when paired with increments
of order at least \(c+1\). The product has order
at least \(-c\) and the multiplicative error has
positive order.

\proofstep{2}{Computing the displacement}\hypertarget{proofstep:5760286}{} 

Take \(C\in F\) of order \(\ge-r\) a centre of
\(\nu\) on \(U_F^{c+1}\), using a true midpoint
centre if the height is smaller. For
\(t=t_0+t_1 z_P\in\pp_P^{c+1}\) the difference
of the two norm pullbacks at \(1+\ell t,1+t\)
is the phase of \(C(\tau_E-\tau_P)t_1\).
Indeed the remaining norm terms change by orders
at least \(c+1+q+1\) or
\(c+1+(L_0+1)/2\), both \(>r\).
The norms of the two units already lie in \(U_F^{c+1}\).

The shear for \(\nu\) in \eqref{calc:291b} contributes also
the phase of \(-\varpi^a C^2 t_1\).
To see this put \(w=\varpi^a C,\ Y=w e_{12}\)
and \(e_1=1+\ell t\). The multiplicative commutator
of \(1+Y\) with \(M_{e_1}\) is in grade
\(m-2r+c+1\ge a\). The linear term has zero trace
against \(\gamma\). The quadratic term is
\(-w^2 t_1 e_{12}M_{e_1}^{-1}\), whose trace
against \(\gamma\) is
\(-\varpi^a C^2 t_1(1+t_0)/N(e_1)\).
The last unit multiplier may be removed since
\(a-2r+2\lceil c/2\rceil>0\), using \(m>3r\)
and the actual orders
\(v_F t_1\ge\lfloor(c+1)/2\rfloor,\  v_F t_0\ge\lceil(c+1)/2\rceil\).
The same computation works when the shear is
unnecessary, as the extra phase is then trivial.
The commutator has determinant one. Hence by
\(\psi_P^\circ(t/z_P)=\psi_F(t_1)\) and \eqref{calc:296b},
\begin{equation}\label{calc:296c}
\fitmath{.86\linewidth}{\ell^{-1}x_\nu-x\equiv
       \frac{C(p_N-p_A)-C^2}{B}
       \equiv\frac{Ck+C^2}{B}
                       \pmod{\pp_P^{-c}} .}
\end{equation}
The errors have orders at least \(m-2r-2q\ge-c\)
and \(m-4r+2e>0\), respectively.

Finally put \(X=x-C/s_P\). For all such \(t\)
one has
\(\psi_P^\circ(Xt)=\psi_F(C N_P t).\)
This is just the difference between the norm and
the trace in \(N_P(1+t)\). Since \(v_P X\ge-r\)
and \(v_P(Xt)\ge-c>-i/2\), \eqref{calc:278i} gives
\begin{equation*}
\fitmath{.987\linewidth}{NX\equiv (k/Ns_P) C
                                   \pmod{\pp_F^{-c}} .}
\end{equation*}
Here the norms of the \(t\)'s through the required
orders fill each shell: the norm detects units
through \(c<i\), and \(v_Pt\ge c+1\).
Equivalently one may use surjectivity on units
modulo \(U_F^{c+1}\) and trace duality.
Both \(X^2/NX\) for \(X\ne0\) and \(s_P^2/Ns_P\)
are one modulo quadratic grade \(i\), by the
ramification bound. Consequently
\begin{equation*}
\fitmath{.987\linewidth}{x^2/H=(C+s_P X)^2/B
                \equiv (C^2+k C)/B
                               \pmod{\pp_P^{-c}} .}
\end{equation*}
The cross term has order \(\ge m-3r-i+2e>0\).
The norm replacement errors have orders at least
\(L_0-2r+i>0\) and \(L_0-2c>0\).
Together with \eqref{calc:296c} this proves \eqref{calc:296a}.
\end{proof}

\begin{lemma}[Dependence of the minimizing quotient on the centre]\label{calcs:E3.38}
Under \eqref{eq:calculation-93}, the congruence \eqref{calc:295e} holds for every \(\nu\in\mathcal X_r(F)\). In particular
\(f_R\) is a well-defined function on the finite group
\eqref{calc:295c}. It remains to prove that this function is
multiplicative.
\end{lemma}
\begin{proof}
\proofstep{1}{A quadratic input for the same displacement}\hypertarget{proofstep:5763305}{} 

First let \(T\) be induced and retain \eqref{calc:296a}.
We use \(G_P\) for the ordinary quadratic coefficient
of \(R_P\) at \(\psi_P^\circ\), in the quadratic
coefficient field over \(P\), and let \(\mathcal N\)
and \(\mathcal T\) denote its norm and trace to \(P\).
Put
\begin{equation*}
\fitmath{.987\linewidth}{G_* =G_P+G_P^2/H,\qquad
      n_*=\mathcal N G_*,\quad p_*=\mathcal T G_*,
               \qquad x_*=x+x^2/H .}
\end{equation*}
Since \(L_0>u/2\), \(G_*\) still has order \(-u\)
in the coefficient field. We obtain
\begin{equation}\label{calc:297a}
\fitmath{.86\linewidth}{b_{R\nu}\equiv
          N_{P/F}\!\left(B^2(n_*+p_* x_*+x_*^2)\right)
                                      \pmod{U_F^{c+1}} .}
\end{equation}
Indeed \((1+\Ad^0 T)R\nu\) is induced
from \((1+\eta)R_P\nu_P\). At the normalized character
on \(P\) the first low variation in \eqref{calc:293b} evaluates
at the norm of \(G_P+x\), the second at that of
\(H+G_P+x\). The first follows from the lower quadratic
formula, and the second from the upper formula since
the low variation has height \(\le c<L_0/2\).
Here one can take the actual midpoint centre of
\(\nu_P\) as \(x\). The two arithmetic factors for
the raw additive character give a further \(s_P^4\)
in the product of the two evaluation points.
Thus their product is
\begin{equation*}
\fitmath{.987\linewidth}{s_P^4 \mathcal N\big((G_P+x)(H+G_P+x)\big)
               = B^2\mathcal N(G_*+x_*+2G_P x/H).}
\end{equation*}
The last summand inside the norm has relative order
at least \(2e+L_0-r>c\) in \(P\) units. Taking
norms gives \eqref{calc:297a}.

For the trace we have, with \(p_P=\mathcal T G_P\),
\(p_*=p_P+(p_P^2-2\mathcal N G_P)/H .\)
The last numerator term divided by \(H\) has order
at least \(2e+L_0-u>0\). Since \(p_P\) is a centre
for \(D_P\) on \(U_P^{c+1}\), \eqref{calc:296a} gives
\begin{equation}\label{calc:297b}
\fitmath{.86\linewidth}{p\equiv\ell p_*\pmod{\pp_E^{-c}},\qquad
      n\equiv\ell n_*\pmod{U_E^{c+1}}.}
\end{equation}
For the second (multiplicative) congruence use \eqref{calc:297a}
at zero, the defining match \(N_{E/F}(\gamma^2 n) \equiv b_R\), and \eqref{calc:296b}. The norm comparison under
\(\ell\) in \eqref{calc:296a} applies to \(n_*\) itself, and the
norm from \(E\) detects every unit grade through
\(c<l\). This proves \eqref{calc:297b}.

Apply \(\ell\) to the polynomial in \eqref{calc:297a}. It
respects products through relative grade \(c\),
and by \eqref{calc:296a}, \eqref{calc:297b} the two trace and centre
errors have orders at least \(-c\). Their products
with quantities of order at least \(-r\) have
relative order at least \(u-r-c\ge c+1\) compared
with the norm of order \(-u\). Thus \eqref{calc:297a} becomes
precisely \eqref{calc:295e}. This proves the assertion for
every induced \(T\), including \(m=3i\).

\proofstep{2}{Descent at a primitive test}\hypertarget{proofstep:5766191}{} Suppose now that \(T\) is primitive. 

Take the tame imprimitivizing cubic \(J/F\) of \(T\),
and put \(t=e(J/F)\). Its induced break is \(ti\).
We use \(u'=tu,\ r'=(u'-1)/2,\ c'=\lfloor u'/4\rfloor\).
For each \(R\nu\) occurring in \eqref{calc:295e} the evaluation
class in \eqref{calc:293b} over \(J\) satisfies
\begin{equation}\label{calc:297c}
\fitmath{.86\linewidth}{b_{(R\nu)_J}\equiv b_{R\nu}
                                  \pmod{U_J^{c'+1}}.}
\end{equation}
Here the left side uses \(T_J\). To verify this for
cyclic \(J/F\), apply the argument of \eqref{calc:287b} to the
variation of \((1+\Ad^0 T)R\nu\)
through height \(c\). Its smallest slope is \(u/2\),
and after restriction the formula \eqref{calc:293b} holds
through \(c'\). The latter evaluation class is
Galois invariant. At pulled-back ground twists
the variations cube by 4.9, hence its norm is the
cube of the original class through \(c\). Its leading class is the ground class. Indeed put \(V=(1+\Ad^0 T)R\nu\), whose smallest slope is \(u/2>0\).
For a tame character \(\alpha\) of \(J^\times\), put
\(\alpha_0=\alpha|_{F^\times}\).
The tame virtual representation
\(\Ind_{J/F}(\alpha-1)-(\alpha_0-1)\)
has dimension zero and trivial determinant, by the
determinant formula for induction and local reciprocity.
Thus induction in dimension zero and
\cite[4.6]{DeligneHenniart} give
\(w_J(V_J(\alpha-1))=w_F(V(\alpha_0-1))\). This determines the embedded leading digit even if cubing is noninjective on residue characters. Since \(t(c+1)>c'\), the cube argument
on principal units proves \eqref{calc:297c}. For an unramified
cubic one can also use \eqref{calc:293b} directly by unramified
lifting.

For noncyclic \(J/F\) use the unramified quadratic
\(K/F\). The classes in \eqref{calc:293b} are unchanged under
this unramified step, on \(F\) and on \(J\).
Indeed in the primitive description the cubic
monomial field stays a field, as does the quadratic
inducing field in the induced description. The odd
coefficients lift unchanged, and scalar centres
lift by the ordinary unramified norm law. Hence
the products of the evaluation points in \eqref{calc:293b},
including the additive scalings and field norms,
are unchanged. The cyclic argument over \(K\)
now gives \eqref{calc:297c} by intersection.

By \eqref{calc:287a} and unramified lifting the coefficient
at \(T_J\) can be taken to be \(\gamma\). Applying
the same assertion to \(T\nu\) at that coefficient
shows that \(\phi_J(\nu_J)\) agrees on principal
units with the norm pullback of \(\phi(\nu)\).
The same holds for \(D\). The normalized additive
scaling \(s_E=\gamma/(\gamma-\gamma^\sigma)\)
is unchanged. Therefore \(x_\nu\) and \(p\) may
serve as the centres over \(EJ\) on grade \(c'+1\):
the trace of such an increment has ground grade
at least \(c+1\), and the higher norm terms have
ground grade \(>u/2\). Here \(t r\le r'\).
Also \(n\) itself gives the prescribed norm class
over \(EJ\), by \eqref{calc:297c} at \(\nu=1\) and the
commutation of the quadratic norm with extension.
The pair \(p,n\) is realized there by the same
quadratic polynomial, still of odd norm valuation
\(-tu\), with the required label chosen by \eqref{calc:293a}.
Thus the induced result over \(J\) gives \eqref{calc:295e}
with all the original quantities, modulo
\(U_J^{c'+1}\). Its intersection with \(F^\times\)
is \(U_F^{c+1}\), proving the assertion.

Consequently the remaining condition \eqref{calc:295b} can be
tested on any section of the centre classes. It is
now an identity of a function on a group of order
\(Q^{r-c}\), with the explicit group operation of
\eqref{calc:295b}. The proof of \eqref{calc:297a} establishes independence
of the section, without assuming multiplicativity.
\end{proof}

\begin{lemma}[Variation of the multiplicativity defect]\label{calcs:E3.39}
Assume \eqref{eq:calculation-93} and suppose that the minimizing test is induced. For two ground inputs \(R_1,R_2\) with the same determinant and the same coefficient norm class through grade \(c\), choose the same compact reference in \eqref{calc:295a}. Then
\begin{equation}\label{calc:298a}
\fitmath{.86\linewidth}{f_{R_1}/f_{R_2}\in\widehat H,\qquad H=U_L^1/(U_E^1 U_L^{r+1}).}
\end{equation}
Thus the multiplicativity defect is identical throughout each such fiber. One representative per determinant and norm class still has to be treated.
\end{lemma}
\begin{proof}
Here are the details of the change of group needed for this assertion. In the notation of \eqref{calc:296a}--\eqref{calc:297a}, the two restricted inputs over \(P\) admit the same coefficient \(g\). Indeed their ground root ratio is constant through height \(c\) by ordinary low variation. The same is true on \(P\), by induction applied to the product of that ratio and its \(\kappa_P\)-translate, \eqref{calc:294a}, and norm surjectivity on characters of height at most \(c<i\). Their restricted determinants agree. We now use the common-coefficient statement of \eqref{calc:293a}. Write \(K=P[g]\) and \(\vartheta\) for the quotient of the two compact field labels, in the order \(1/2\). It is trivial on \(P^\times U_K^{r+1}\). Put \(g_*=g+g^2/H_0\) with \(H_0=(B-B^\sigma)/s_P\) as in \eqref{calc:296a}, and \(q_0(x)=x+x^2/H_0\). The odd valuation \(v_K(g_*)=-u\) gives \(K=P[g_*]\).

In the arithmetic ratio at \(\nu\) divided by that at one, induce from \(P\) as in \eqref{calc:297a}. Write \(x\) for a midpoint centre of \(\nu_P\). The lower quadratic formula gives the inverse value of \(\vartheta\) at \(1+x/g\). The upper formula gives its inverse value at \((1+g/(H_0+x))/(1+g/H_0)\), since \(H_0+x\) is ordinary for \(\eta\nu_P\) above half the height of \(\eta\). Modulo scalars the latter argument is \(1+x/(H_0+g)\). The product of the two arguments is exactly
\(1+q_0(x)/g_*+2gx/(H_0g_*).\)
The last term has \(K\)-order at least \(2(v_P(2)+L_0-r)\ge r+1\), since \(r<i\le 2v_F(2)=v_P(2)\) and \(L_0\ge i\). Therefore the ratio is the inverse value at \([1+q_0(x)/g_*]\) in \(U_K^1/(U_P^1U_K^{r+1})\). All additive scalings cancel in the ratio because the determinants coincide.

The map from the compact group to this last group takes the centre coordinate \(X\) to \(\ell^{-1}X\), using \(G\) and \(g_*\) respectively in \eqref{calc:295c}. It is an isomorphism. To verify the group law use \eqref{calc:295b} on both sides. The additive isometry \(\ell\) respects each nonzero product to relative order at least \(k=\min(L_0,2\lfloor m/4\rfloor+2)>r\) by \eqref{calc:296b} and the affine multiplication calculation following it. The same estimate holds for inverses by applying it to a product equal to one. All numerator terms have order at least \(-r\), and the denominator is a principal unit. Replacing the transported trace by \(p\) costs order at least \(-c+1\) in the numerator because \(v(XY/n)\ge1\). Replacing the norm by \(n\) costs at least \(-r+1+c+1\) there and at least \(1+c+1\) in the denominator by \eqref{calc:297b}. All errors in the quotient thus have order at least \(-c\), since \(r\le2c+1\). This proves compatibility with multiplication. Bijectivity follows from the additive isometry on the centre quotients. Finally \eqref{calc:296a} identifies \(\ell^{-1}x_\nu\) with \(q_0(x)\) in that quotient. Pulling back \(\vartheta^{-1}\) proves \eqref{calc:298a}.
\end{proof}

\subsection{Odd descent and the scalar discrepancy}

\begin{lemma}[Odd-degree descent of the defect]\label{calcs:E3.40}
For a primitive minimizing test in the range \eqref{eq:calculation-93}, take the tame cubic \(J/F\) of \eqref{calc:297c}, over which the test is induced, and set \(t=e(J/F)\). For each ground \(R\) and a reference \(\rho_0\) in \eqref{calc:295a}, one can use the true rank-two restriction of \(\rho_0\) over \(EJ\) as the reference upstairs. For that choice,
\begin{equation}\label{calc:298b}
\fitmath{.86\linewidth}{f_{R_J}(\nu_J)= f_R(\nu)^3 .}
\end{equation}
In particular \eqref{calc:298a} holds for primitive tests too. More generally a proof of \eqref{calc:295b} for all induced tests in \eqref{eq:calculation-93} suffices for all primitive tests there.
\end{lemma}
\begin{proof}
To check the labels, write \(\lambda=\phi(\nu)\). The last part of \eqref{calc:297c} identifies \(\phi_J(\nu_J)\) and \(\lambda\circ N_{EJ/E}\) on principal units. Their quotient is trivial on \(J^\times\) by the scalar restriction in \eqref{calc:291b} and norm compatibility on \(J^\times\). It is therefore unramified, of order dividing two, since \(EJ/J\) is totally ramified quadratic. In the fixed-coefficient presentation, changing just the field label multiplies the untwisted standard root by its inverse at \(\gamma\), by the odd quadratic formula in \eqref{calc:258a}. On the other hand induction and \cite[4.9]{DeligneHenniart} give
\(w_J(T_J\nu_J)/w_J(T_J)=(w_F(T\nu)/w_F(T))^3.\)
Indeed the two dimension-zero factors are the tame permutation representation minus three and \(\nu-1\); their largest breaks are at most zero and \(r<m/2\), respectively, against the slope \(m/2\) of \(T\). Here and below trace additive characters are used. Thus the label quotient is one at \(\gamma\) of odd \(EJ\)-valuation \(-tm\), which kills its possible unramified sign. This proves full equality of the two lifted labels, also for \(\nu=D\).

By \eqref{calc:287a}, or unramified lifting, the restricted compact rank-two input has coefficient \(G\) and determinant \(\omega\circ N_{EJ/E}=\phi_J(D_J)\). Its norm is the required upstairs norm by \eqref{calc:297c} at one. Thus it is an admissible reference. We apply the same induction and 4.9 to \((1+\Ad^0T)R\) against \(\nu-1\), and over \(E\) to the rank-two parameter of \(\rho_0\) against \(\lambda-1\). Both smallest slopes are \(u/2>r\). The normalized arithmetic and compact root variations upstairs are consequently their ground cubes. The normalized label value at \(\gamma\) cubes as well, since its norm is \(\gamma^3\). This proves \eqref{calc:298b}.

The map on \eqref{calc:295c} sends a ground centre \(X\) to the same element of \(EJ\) with the same coefficient \(G\). This is a homomorphism by the rational law \eqref{calc:295b}, since \(tr\le (tu-1)/2\) and \(tc\le \lfloor tu/4\rfloor\), and it identifies the centre of a pulled-back twist by the trace and higher norm bounds in \eqref{calc:297c}. For any ground centre choose its scalar representative \(\nu\) of two-power order by removing its unramified and tame parts, which preserves the centre. Then \(\lambda\) has two-power order by \eqref{calc:291b}. \cite[4.2(i)]{DeligneHenniart} gives two-primary values for each normalized root variation, since the low virtual character has determinant of two-power order and largest slope below \(u/2\). The value at \(\gamma\) is also two-primary. Cubing is injective there. Thus a vanishing multiplicativity defect upstairs implies a vanishing defect on the three corresponding ground centres, as required. For \eqref{calc:298a} apply this argument to the quotient for two ground inputs, choosing a common ground reference. Their upstairs arithmetic coefficient norm classes agree by \eqref{calc:287a} applied at a common ground coefficient, or by unramified lifting. Their upstairs reference is common, so \eqref{calc:298a} in the induced case applies.

The local variation theorems used here are \cite[4.2 and~4.9]{DeligneHenniart}.
\end{proof}

\begin{lemma}[The scalar discrepancy under a midpoint change]\label{calcs:E3.44}
For an induced test in \(m/2<u<2i\), changing the quadratic reference coefficient within the prescribed determinant and norm class changes the normalized response only by a character. For the companion coefficient and transported labels described below, the remaining scalar discrepancy and the midpoint change give the exact factorization \eqref{calc:298j} of \(f_R\).
\end{lemma}
\begin{proof}
We use the same scalar calculation for all the centres in
$m/2<u<2i$. For an induced test retain $K=P[g]$, $H_0$,
$q_0$, $g_*$ from \eqref{calc:298a} and put
$p_*=\mathcal T g_*,\ n_*=\mathcal N g_*$.
We use the quadratic companion $G$ with trace $\ell p_*$ and
norm $\ell n_*$. This is a coefficient of the required norm
class by \eqref{calc:297b} and the ordinary criterion in Proposition~\ref{calcs:A1.1}.
At fixed determinant \eqref{calc:293a} realizes the reference
at $G$, and \eqref{calc:295d} changes the normalized
response only by a character. For $\beta=\nu_P$ put

\(\Delta_\beta(v)=\phi(\nu)(\ell v)/\beta(v),\qquad v\in P^\times.\)
This is a multiplicative character because \(\ell\) respects products up to relative order \(k=\min(L_0,2\lfloor m/4\rfloor+2)>r\). Every character of height at most \(r\) is allowed for \(\beta\) by shallow restriction. In particular \(\Delta_{D_P}\) uses the ground determinant \(D\). Put
\begin{equation*}
\fitmath{.987\linewidth}{Z(x)=1+q_0(x)/g_*,\quad A(x)=B^2 n_*\mathcal N Z(x),\quad J(x)=1+x/(H_0+g).}
\end{equation*}
Let $x$ be a centre of $\beta$ on $U_P^{c+1}$,
$v_Px\ge-r$. We compute the normalized function before
constructing any match.

For verification extend \(\ell\) to an additive isometry \(j:K\longrightarrow E[G]\) by \(a+b g_*\mapsto\ell a+(\ell b)G\). The two summands have distinct valuation parities. Reduction of a product with \(g_*^2=p_*g_*-n_*\) and the same equation at \(G\) shows \(j\) respects multiplication up to relative \(K\)-order \(2k\): all terms before summation have order at least the order of the product, and \(\ell\) has relative precision \(k\) on their base coefficients. The trace term in the quadratic reduction has order at least that of the norm term because \(v_P(p_*)\ge-r\). Likewise \(N(jw)\) agrees with \(\ell(\mathcal Nw)\) to relative base order \(k\), by the quadratic norm polynomial and the opposite parities in the basis. Since \(2k\ge u+1\), pulling back a compact field label \(\xi_0\) defines a character on \(K^\times\). Both low field labels kill grade \(u+1\) by their ordinary laws. With \(\xi\) the label at \(g\), write \(\Theta=(\xi_0\circ j)/\xi\). On ground scalars of \(K/P\) this is \(\Delta_{D_P}\), by \eqref{calc:291d}.

For these labels the response in \eqref{calc:295a} is

\begin{equation}\label{calc:298j}
\fitmath{.86\linewidth}{f_R(\nu)=\Theta(Z(x))\,
                          \Delta_\beta(A(x))/\eta(\mathcal NJ(x)).}
\end{equation}
For the lower factor at $g$, \eqref{calc:258a}
gives
$\psi_P^\circ(2x)\xi(1+x/g)^{-1}\beta(\mathcal N(g+x))^{-1}$.
A centre on the common grade suffices. Changing a true centre by
$z$ with $v_Pz\ge-c$ multiplies the field argument by
$1+z/(g+x)$ in its ordinary range. The norm increment is
ordinary for the twist as well, with quadratic error of order at
least $2(u/2-c)-r>0$. The two extra linear terms sum to
$\mathcal T((g+x)z/(g+x))=2z$, cancelling the additive change.
For the upper factor at $H_0+g$ use \eqref{calc:258a} for $\eta\beta$ and
$\eta$ at $H_0+x,H_0$ with full label
$\xi(\eta\circ\mathcal N)$. The former centre is valid since
$L_0>r$. The Tate quotient is
$\psi_P^\circ(x)\eta(1+x/H_0)^{-1}\beta(H_0+x)^{-1}$,
whose square cancels the scalar denominators in the upper ratio.

All explicit \(\psi^\circ(2x)\) phases are one since \(v_P(2)\ge i>r\), and the same holds over \(E\). The product of the two arguments in the \(\xi\)-evaluation is \(Z(x)+2gx/(H_0g_*)\). The extra term has quadratic order at least \(2(v_P(2)+L_0-r)>u\), so the full label ignores it. Its norm also has sufficient precision for \(\beta\): the relative quadratic error has order at least \(2r+2\), so the trace and norm increments have base order at least \(r+1\). Including the raw additive rescaling multiplies the combined \(\beta\)-evaluation point by \(s_P^4\) as in \eqref{calc:297a}, and \(s_P^4H_0^2=B^2\). This gives \(A(x)\) as the full arithmetic scalar argument and \(\eta(\mathcal NJ(x))^{-1}\) as the remaining upper label. On the compact side \(\ell q_0(x)\) is an allowed centre by \eqref{calc:296a}; its field argument agrees with \(jZ(x)\) through grade \(u+1\) by multiplicative precision, including inversion. The scalar argument, including \(\gamma^2\), agrees with \(\ell A(x)\) through relative grade \(r+1\), since \(\ell B=\gamma\) and \(n=\ell n_*\). Taking the ratio gives \eqref{calc:298j}.
\end{proof}

\begin{lemma}[Evaluation of the inducing-field discrepancy]\label{calcs:E3.45}
Every $\Delta_\beta$ is quadratic or trivial. There is an additive-valued homomorphism

\begin{equation}\label{calc:298k}
\fitmath{.86\linewidth}{L:P^\times\longrightarrow\pp_P^{c+1}/\pp_P^{r+1},\qquad
  \Delta_{\beta_x}(v)=\psi_P^\circ(xL(v)).}
\end{equation}
\end{lemma}
\begin{proof}
Indeed \(\Delta_\beta=1\) for \(\Sw\beta\le c\) by \eqref{calc:291b} and the congruence of norms of all nonzero elements under \(\ell\) in \eqref{calc:296a}. The map \(\beta\mapsto\Delta_\beta(v)\) is multiplicative. The quotient by these low twists is the additive group of centres \(\pp_P^{-r}/\pp_P^{-c}\), and its additive dual at conductor ideal \(\pp_P\) gives exactly \eqref{calc:298k}. This additive group is killed by two since \(v_P(2)>r\).

Here is an intrinsic formula for \(L(v)\) on \emph{all} arguments. It is zero on \(F^\times\) by scalar restriction. Every nonscalar \(v\) is a ground multiple of \(B+C_0\) for some \(C_0\in F\). For \(v_F C_0\ge0\) set \(h=0\), otherwise put \(h=-v_F C_0\); allow \(C_0=0\). Set \(M=\max(m,2h)-i\). Define \(a_0\) by the ordinary trace-duality condition
\begin{equation*}
\fitmath{.987\linewidth}{\psi_F(\Tr_{P/F}(a_0 t))=\psi_F(C_0 N_{P/F}t)
            \qquad (v_Pt\ge M-r).}
\end{equation*}
Then
\begin{equation}\label{calc:298l}
\fitmath{.86\linewidth}{L(B+C_0)\equiv a_0/(B+C_0)
                                 \pmod{\pp_P^{r+1}}.}
\end{equation}
To prove it, take a ground character \(\mu\) of height \(h>0\) with true midpoint coefficient \(C_0\), by extending the prescribed ordinary law. For integral \(C_0\) use the trivial character, which is ordinary at \(C_0\) on principal units. The character \(\chi\mu_P\) has height \(M\) by \eqref{calc:291c}; \(M\ge m-i\ge2i>2r\). On the ideal in the display, \(\chi\) is ordinary at \(B\) for the raw trace character, and \(\mu(N(1+t))\) equals \(\psi_F(C_0(\Tr t+Nt))\). For the latter assertion the trace increment has order at least \(\lfloor(M-r+i+1)/2\rfloor>h/2\), and \(v_F Nt\ge M-r>h/2\). These inequalities follow by separating \(2h\le m\) and \(2h>m\), using \(r<i\le m/3\). Since \(M-r>M/2\), the full character is ordinary on this ideal. Subtracting the two linear terms gives the trace-duality condition, including existence of \(a_0\). The raw trace character has conductor ideal \(\pp_P^{1-i}\), so \(a_0\) is determined modulo \(\pp_P^{1-i-M+r}\); division by \(B+C_0\) of order \(-M-i\) gives precisely the stated precision.

On the arithmetic side the ratio of the standard roots of \(T\mu\nu\) and \(T\mu\) is \(\beta(B+C_0+a_0)^{-1}\), by rank-one low variation after induction. The coefficient on grade \(M-r\) suffices because changing a true midpoint centre by the annihilator of that ideal changes it only in relative order \(r+1\). On the compact side the ratio is \(\phi(\nu)(\gamma+C_0)^{-1}\) by the fixed-coefficient formula \eqref{calc:258a}. Since \(\ell(B+C_0)=\gamma+C_0\), this proves \(\Delta_\beta(B+C_0)=\beta(1+a_0/(B+C_0))\). Its triviality on characters through \(c\) puts the argument in \(U_P^{c+1}\); applying the ordinary law of \(\beta_x\) gives \eqref{calc:298l}.
\end{proof}

\subsection{Logarithmic derivatives and polynomial interpolation}

\begin{lemma}[A common rational expression for the signs]\label{calcs:E3.46}
In the inducing-field setup of \eqref{calc:298k}, write \(s=s_P\) and, for \(w=a+bB\in P^\times\), put
\[
 [x,w]=\psi_F\!\left(N_{P/F}(sx)\frac{ab}{N_{P/F}w}\right).
\]
Then \(\Delta_{\beta_x}(w)=[x,w]\) for every centre with \(v_Px\ge-r\) and every \(w\in P^\times\). On \(U_P^{L_0-r}\), the inducing character satisfies \(\eta(e)=[H_0,e^\sigma]=[H_0,e]\).
\end{lemma}
\begin{proof}
Write $s=s_P$, $D_B=B-B^\sigma$. For $w=a+bB$ with $a,b\in F$ put

\begin{equation*}
\fitmath{.987\linewidth}{k(w)=ab/N_{P/F}w,
   \qquad [x,w]=\psi_F\big(N_{P/F}(s x)\,k(w)\big).}
\end{equation*}
Then for every centre \(v_P x\ge-r\) and every argument, including shallow units and uniformizers,
\begin{equation}\label{calc:298m}
\fitmath{.86\linewidth}{\Delta_{\beta_x}(w)=[x,w].}
\end{equation}
Indeed, if \(b\ne0\), put \(C_0=a/b\) in \eqref{calc:298l}. In its defining trace pairing insert the particular argument \(t=sx/(B+C_0)\). Its order is at least \(M-r\), since \(v_Ps=-i\) and \(v_P(B+C_0)=-M-i\). By \eqref{calc:298k} the phase on the left of that trace pairing is exactly \(\Delta_{\beta_x}(B+C_0)\); the phase on the right is \(\psi_F(N(sx) C_0/N(B+C_0))\). Now \(C_0/N(B+C_0)=ab/Nw\), and both expressions are invariant under multiplying \(w\) by a ground scalar. If \(b=0\), both sides are one.

The inducing-character evaluation uses the same function. For \(e\in U_P^{L_0-r}\),
\begin{equation}\label{calc:298n}
\fitmath{.86\linewidth}{\eta(e)=[H_0,e^\sigma]=[H_0,e].}
\end{equation}
To verify this, \(e/e^\sigma-1\) has grade at least \(L_0-r+i=m-i-r>(m-i)/2\). Thus the inducing character \(\chi\), of height \(m-i\), is ordinary there at its raw midpoint \(B\). For \(e=a+bB\) a direct quadratic trace gives
\begin{equation*}
\fitmath{.987\linewidth}{\Tr_{P/F}\!\left(B(e/e^\sigma-1)\right)
    =\frac{(e-e^\sigma)(Be-B^\sigma e^\sigma)}{Ne}
    =-D_B^2 k(e^\sigma).}
\end{equation*}
As $sH_0=D_B$ we have $N(sH_0)=-D_B^2$. This proves
the first equality. For the second, apply it to $e^\sigma$ and
use $\eta(e)^2=\eta(e/e^\sigma)=1$, since
$v_P(e/e^\sigma-1)\ge L_0-r+i>L_0$.
\end{proof}

\begin{lemma}[Logarithmic derivatives of the sign characters]\label{calcs:E3.49}
In the inducing-field setup of \eqref{calc:298m}--\eqref{calc:298n}, let \(\delta(a+bB)=bB\). The rational sign pairing has the logarithmic expression
\begin{equation}\label{calc:298u}
 [x,w]=\psi_P^\circ\!\left(\frac{x^2}{H}\frac{\delta w}{w}\right)
\end{equation}
for \(v_Px\ge-r\) and \(w\in P^\times\), and also for \(x=H\), \(w\in U_P^{L_0-r}\). The matrix expression \eqref{calc:298v} defines a multiplicative character; it is trivial above filtered grade \(r\), and restricts on scalar arguments \(v\) to \([p_g,v]\).
\end{lemma}
\begin{proof}
\proofstep{1}{A logarithmic derivative on the inducing field}\hypertarget{proofstep:5788344}{}  We use \(H=H_0\), \(s=s_P\), \(D_B=B-B^\sigma\), \(L_0=-v_PH\), and define the additive \(F\)-linear operator \(\delta(a+bB)=bB\) on \(P\). We have \(v_P(\delta w)\ge v_Pw\) by parity. To verify \eqref{calc:298u}, write \(w=a+bB\). The exact coefficient expressing the exponent of \eqref{calc:298m} at \(\psi_P^\circ\) is \((s^\sigma Nx/D_B)(a/w^\sigma)\). Indeed \(\Tr(w/D_B)=b\). Subtract \(s^\sigma Nx/D_B\); its raw trace after multiplication by \(s\) is zero. The remaining coefficient is \((B^\sigma)^2 (Nx)b/(D_B^2w^\sigma)\). Its ratio to \((x^2/H)(bB/w)\), when nonzero, lies in \(U_P^i\) by the quadratic ramification bound applied to \(B,x,w\). The latter expression has order at least \(L_0-2r\ge-r\) for a low centre. At \(x=H\), the order is at least \(-r\) because \(v_P(\delta w)\ge L_0-r\) on this subgroup. Since \(i>r\), the phases agree. The cases with zero numerator follow directly.

For \(a,b\in P\) write their \(B\)-coefficients as \(a_1,b_1\). The exact product error is
\(\delta(ab)-a\delta b-b\delta a=-B D_B a_1b_1.\)
It has order at least \(v_Pa+v_Pb+i\). This precision, also for matrix products, will suffice even when the two conjugates of the low coefficient are arbitrarily close.

\proofstep{2}{A character on the quadratic coefficient field}\hypertarget{proofstep:5789967}{}  We use \(K=P[g]\) and the basis \((1,g)\); write \(G=M_g\) for its multiplication matrix in this proof. We use \(s_1=u/2=r+1/2\) and base orders throughout. On vectors use the weighted order \(\min(v_P a,v_P b-s_1)\) for \((a,b)\). It equals the field order by the opposite parities. For matrices use the induced filtration order \(\nu\), the minimum of the entry orders plus row weight minus column weight, with weights \((0,-s_1)\). Then \(\nu(M_w)=v_K(w)/2\), \(\nu(M_w^{-1})=-\nu(M_w)\), and \(v_P\tr A\ge\nu(A)\). Apply \(\delta\) entrywise; it preserves this filtration and the Leibniz error at \(A,A'\) has order at least \(\nu(A)+\nu(A')+i\) by the scalar bound. For a nonzero field multiplier \(W\) put \(L_W=W^{-1}\delta W\) and define
\begin{equation}\label{calc:298v}
\fitmath{.86\linewidth}{\mathcal D(W)=\psi_P^\circ\big(H^{-1}\tr(G^2 L_W)\big).}
\end{equation}
This is a multiplicative character. In fact \(L_{WW'}\) equals \((W')^{-1}L_WW'+L_{W'}\) modulo matrix order \(i\). The conjugation disappears under the trace against \(G^2\). The remaining error has positive order since \(\nu(G^2/H)=L_0-u\ge-r\) and \(i>r\). Also \(\mathcal D\) is trivial on \(I+S\) for \(\nu(S)>r\). On scalars \(v\) its value is \([p_g,v]\) by \eqref{calc:298u}, since \(\tr(G^2)=p_g^2-2\mathcal N g\) and \(v_P(2)+L_0-u>0\).
\end{proof}

\begin{lemma}[Polynomial interpolation with a coefficient derivative]\label{calcs:E3.51}
We use the inducing field \(P\), \(\delta(a+bB)=bB\), and unramified extensions \(P_k=Pk\) as in \eqref{calc:298u}, with trace additive characters. The operator extends by the same rule over \(k\), commutes with unramified conjugation and has product error of relative order at least \(i\). Suppose a system of continuous characters \(\Phi_k\) on \(1+t\OO_{P_k}[[t]]\) commutes with unramified norms as in \eqref{calc:289d} and is given on unit linear factors by
\begin{equation*}
\fitmath{.987\linewidth}{\Phi_k(1+y t)=\psi_{P_k}^\circ\big(A(y)+D(y)\delta y\big).}
\end{equation*}
Here \(A(y)=\sum_{j\ge1}a_j y^j\), \(D(y)=\sum_{j\ge0}b_j y^j\) have coefficients in \(P\) tending to zero, and \(v_P b_j>-i\) for all \(j\). Continuous here uses coefficientwise congruences and truncations, as in \eqref{calc:289h}. Suppose the equalities are available in arbitrarily large unramified residue extensions. For any square matrix \(S\) over \(P\) of strictly positive filtered order (entry order plus row weight minus column weight), put \(f(t)=\det(I+tS)\). Then
\begin{equation}\label{calc:300a}
\fitmath{.86\linewidth}{\Phi(f)=\psi_P^\circ\left(\tr\big(A(S)+D(S)\delta S\big)\right).}
\end{equation}
The weights may be fractional; all scalar coefficients of \(f-1\) have strictly positive order.
\end{lemma}
\begin{proof}
In addition to the exact Newton sums \(S_j(f)\) of \eqref{calc:289h}, put \(C_j(f)=(-1)^{j-1}[t^j](\delta_{\rm coeff} f)/f\), where the variable is fixed. The product defect bound makes \(C_j\) additive modulo \(\pp_P^i\) on integral series. Taking the product of unramified conjugates gives norm compatibility modulo the same grade. On \(1+yt\) these two expressions are \(y^j\) and \(y^{j-1}\delta y\). Consequently \(\psi_P^\circ(\sum a_j S_j(f)+\sum b_{j-1} C_j(f))\) defines a continuous norm-compatible character: the errors for the second sum have positive order. Both series converge, and each character value uses only finitely many coefficients at finite precision. By \eqref{calc:289h}'s Vandermonde argument, agreement on unit linear factors in the stated unramified extensions gives agreement on \(1+\pp_P t\OO_P[[t]]\). Explicitly, the norms of \((1+(y+\pi_P^a b)t)/(1+yt)\) span the residue of each positive coefficient grade by the vectors \(t/(1+\bar y t)\) and the surjective residue trace. This argument uses norm compatibility of the \emph{two} characters, and involves no extraction of an even root.

For the indicated determinant, the Newton sums are \(\tr S^j\). Formal differentiation of the determinant by its cofactor expansion gives
\begin{equation*}
\fitmath{.987\linewidth}{(\delta_{\rm coeff} f)/f\equiv
          \tr\big((I+tS)^{-1}t\,\delta S\big)
                      \pmod{\pp_P^i[[t]]}.}
\end{equation*}
Indeed each Leibniz error in a determinant monomial gains \(i\), and the row and column weights cancel in every principal minor. Each nonconstant term is integral; division by the integral series with constant term one preserves the bound. Coefficient comparison gives \(C_j(f)\equiv\tr(S^{j-1}\delta S)\) at the required precision. This proves \eqref{calc:300a} without extending \(\delta\) to any ramified eigenvalue field.
\end{proof}

\subsection{Norm compatibility and reduction to induced marks}

\begin{lemma}[Norm interchange for the high quotient]\label{calcs:E3.52}\label{calc:291a}
In \(m/2<u<2i\), let \(i\le d<(m+1)/2\), and work over a base on which \(T,T',R\) are dihedral and some integer \(b\) satisfies \(u/2<b<i\). For the ordinary coefficients and quotient label specified below, interpolation carries the scalar identity \eqref{calc:300b} to the quadratic identity \eqref{calc:300c}. Interchanging the two quadratic norms then identifies the arithmetic quartic quotient with the compact quotient on the indicated even-valuation argument. This assertion concerns the coefficients and the ordinary character. Propositions~\ref{calcs:E3.62}--\ref{calcs:E3.64} treat the full labels at an induced mark, and Proposition~\ref{calcs:E3.65} treats primitive descent.
\end{lemma}
\begin{proof}
In the interval $m/2<u<2i$ we first calculate the high
quotient at $i\le d<(m+1)/2$. We need only the specified
coefficient and the ordinary character here. The label used in
the final comparison will be determined at the minimum.

First work on a base on which \(T,T',R\) are dihedral and an integer \(b\) satisfies \(u/2<b<i\). Keep \(P,E,\ell,H,g,g_*,\mathcal D\) of \eqref{calc:298u}--\eqref{calc:298v}, with $\xi$ the label at $g$. Put \(W=T(T')^\vee=\Ind_{P/F}Z\) and write \(X,\Lambda\) for the full coefficient and field (or split) label of \(Z\) at \(\psi_P^\circ\); write \(P_X(z)=N_X(X+z)\). Every slope of \(Z\) is at least \(i>b\): they are \(d,L_0\) up to the second break, and \((d+L_0)/2\) thereafter, by \eqref{calc:271a}, \eqref{calc:279a}. Disjoint high and low slopes permit the exact unequal-depth calculation preceding \eqref{calc:283a}. We use \(C\) for a midpoint of the compact character \(\theta\) of height \(d\) in \eqref{calc:267a} or Proposition~\ref{calc:270}, \(c=\ell^{-1}C\), and put

\begin{equation*}
\fitmath{.987\linewidth}{Q(z)=z+z^2/H,\quad D(z)=c+Q(z),\quad R_0(z)=H D(z)/P_X(z).}
\end{equation*}
In the common ordinary group \(\theta\) is the quotient of the two labels. We need its unramified norm compatibility only on \(U_E^{d-b}\), including the same midpoint upstairs. For the common group this follows on all principal units from the true rank-two unramified lift. The first-label variation is \eqref{calc:270e}, or the common-group Tate calculation \eqref{calc:268b}.

We use a uniformizer of \(P\), put \(e=\varpi_P^{-b}\) in this calculation, and take as \(a_0\) the generator of the quadratic algebra with trace \(H\) and norm \(Hc\); denote its norm by \(N_0\). Thus \(N_0(1+z/a_0)=D(z)/c\). The algebra is étale: a double root would require \(c=H/4\) of height greater than \(u\). Its root heights are \(d,L_0\) if different on the lower side, or both \((d+L_0)/2\) when \(d\ge L_0\); in either case they exceed \(b\). Define \(\theta_0(1+t)=\theta(1+\ell t)\) on \(v_Pt\ge d-b\). This is a character because the multiplicative error for two increments has order at least \(2(d-b)+k>d\), with \(k=\min(L_0,2\lfloor m/4\rfloor+2)>b\). Consider
\begin{equation*}
\fitmath{.987\linewidth}{\Phi(f)=\Lambda(f(e/X))\,\theta_0(N_0 f(e/a_0))^{-1},
                  \qquad f\in1+t\OO_P[[t]].}
\end{equation*}
The norm lies in the asserted domain: its linear term in \(e/a_0\) has trace of order at least \(d-b\); all higher terms have order at least \(d-b\) since on the equal-height side \(d+L_0-2b>d-b\), and on the other side each root increment already has order at least \(d-b\). The same argument works for all unramified extensions. The high quadratic data lift on principal units as in \eqref{calc:289d}, including the split lift of an unramified induction. The displayed multiplicative precision of \(\ell\) on these increments and its exact compatibility with unramified conjugation imply unramified norm compatibility for \(\Phi\).

Choose a unit \(y\) in any such unramified field, \(z=ey\), and let \(\beta\) vary through characters with this midpoint on grade \(k_b=\lfloor b/2\rfloor+1\). They all descend to ground scalars \(\nu\) as \(b<i\). The midpoint of \(\lambda=\phi_b(\nu)\) is \(\ell Q(z)\) by \eqref{calc:296a} applied with auxiliary Swan \(2b+1\). The ratio of the high quadratic pair roots at \(\nu\) and one is on the arithmetic side
\(\psi_P^\circ(2z)\,\Lambda(1+z/X)^{-1}\beta(s_P^2P_X(z))^{-1}.\)
On the compact side it is \(\psi_E^\circ(\ell Q(z))\theta(1+\ell Q(z)/C)^{-1}\lambda(\gamma(C+\ell Q(z)))^{-1}\) by the first-label variation and the displaced Tate quotient (including the common middle sum at even height as in \eqref{calc:273d}). These ratios agree by the signed dihedral quadratic theorem; after unramified extension the same theorem applies, using the split formula if needed. The compact \(\theta\)-argument agrees with the one defining \(\Phi\) since \(d-b+k>d\), and the additive phases transport by \eqref{calc:296b} since \(b<i\le L_0\). The factors at \(\gamma,C+\ell Q(z)\) transport through \(\ell\) on the height-\(b\) character. Using \(\gamma=\ell B\), \(B/s_P^2=H\), and \(\Delta_\beta(B)=1\), we obtain the scalar identity
\begin{equation}\label{calc:300b}
\fitmath{.86\linewidth}{\Phi(1+yt)=\psi_P^\circ(2z-Q(z))\,\beta(R_0(z))\,
                                  \Delta_\beta(D(z)).}
\end{equation}
The last factor depends only on \(z\), by \eqref{calc:298m}--\eqref{calc:298u} with the larger height bound \(b\). Varying the lower part of \(\beta\) forces \(R_0(z)\in U_P^{k_b}\). In fact \(R_0(ey)-1\in\pp_P^{k_b}\OO_P[[y]]\) coefficientwise: its denominator divided by its constant term is integral and a unit on the ball, its constant prefactor has order zero by the two high slopes, and Vandermonde interpolation of the cleared numerator over a sufficiently large unramified residue field gives the assertion as in \eqref{calc:289f}. Thus \(\beta(R_0(z))=\psi_P^\circ(z(R_0(z)-1))\).

Let \(G=M_g\) in the weighted basis of \eqref{calc:298v}, \(p=\tr G\), \(p_*=\tr Q(G)\). Apply \eqref{calc:300a} to \(S=G/e\), which has order \(b-u/2>0\), and \(f=\det(I+tS)\). The result is
\begin{equation}\label{calc:300c}
\fitmath{.86\linewidth}{\Phi(f)=\psi_P^\circ(2p-p_*)\,\xi(R_0(G))\,\mathcal D(D(G)).}
\end{equation}
Here is the precision of the derivative step. The exponent in \eqref{calc:300b}, using \eqref{calc:298u}, is
\(2z-Q(z)+z(R_0(z)-1)+(z^2/H)\,\delta D(z)/D(z).\)
Write \(D(ey)=c+ey+h_2 y^2\), \(h_2=e^2/H\). In the last term use \(\delta c+(\delta e)y+(\delta h_2)y^2+(e+2h_2y)\delta y\). The Leibniz errors after multiplication by \(h_2 y^2/D(ey)\) have order at least \(i+L_0+d-3b>0\). The coefficient of \(\delta y\) in the exponent has order at least \(L_0+d-3b>-i\) coefficientwise. All series converge on the closed ball, since all the high arguments have positive relative order. These are exactly the hypotheses of \eqref{calc:300a}. Upon evaluating at \(S\), the differentiated terms give \(H^{-1}\tr(G^2 D(G)^{-1}\delta(D(G)))\) modulo positive order. For the quadratic monomial, cyclicity against a rational function of \(S\) makes the two products with \(\delta S\) have the same trace. The same Leibniz error estimate applies to matrices by their filtered order. The other terms give \(2p-p_*+\tr(G(R_0(G)-I))\); the last trace is the ordinary law for \(\xi\), since the coefficientwise bound puts the increment in base order \(k_b>u/4\). This proves \eqref{calc:300c}.

Finally the norm on the auxiliary quadratic algebra satisfies \(N_0 f(e/a_0)=\mathcal N(1+g_*/c)\) by interchanging the two quadratic norms. Its evaluation under \(\theta_0\) is precisely the compact \(\theta(1+p_E/C+n_E/C^2)\), taking \(p_E=\ell p_*,n_E=\ell n_*\) as in Lemma~\ref{calcs:E3.44}. The two nonconstant terms have order at least \(d-b\), so their product errors gain enough precision. By the exact unequal-depth formula preceding \eqref{calc:283a}, the arithmetic quartic root divided by the squared quadratic pair root is

\begin{equation*}
\fitmath{.987\linewidth}{D_P(s_P)^{-2}\psi_P^\circ(2p)\,\Lambda(f(e/X))^{-1}\,\xi(P_X(G))^{-1}.}
\end{equation*}
By \eqref{calc:267a}, \eqref{calc:268b}, or \eqref{calc:270b} when applicable, the corresponding compact ratio is
\begin{equation*}
\fitmath{.987\linewidth}{D_P(B)^{-1}\psi_P^\circ(p_*)\,\theta_0(N_0 f(e/a_0))^{-1}
                             (\xi/\mathcal D)(D(G))^{-1}.}
\end{equation*}
Here $D(G)=c+g_*$ has even valuation in the quadratic field.
With the indicated quotient label on this argument, equality
reduces to \eqref{calc:300c} by
$R_0(G)=H D(G)/P_X(G)$, $D_P(B)=D_P(s_P)^2D_P(H)$
and $\mathcal D^2=1$ (use $v_P(2)>r$ and $L_0-u\ge-r$).
In the induced argument below the same calculation is used
with the label from \eqref{calc:301k} and
the range check in the proof of Proposition~\ref{calcs:E3.63}.
\end{proof}

\begin{lemma}[Norm compatibility on the test intersection]\label{calcs:E3.53}
Let \(a=(m+1)/2\), \(v=m-d<a\), \(l=a-v\), and take the actual two companion presentations and \(\theta\) in Proposition~\ref{calc:270}. Let \(J/F\) be unramified or a tame cubic step as in \eqref{calc:287a}, put \(t=e(J/F),\ a_J=(tm+1)/2,\ l_J=a_J-tv\), and use the same coefficients \(\gamma,\gamma'\) upstairs. On the whole domain of the lifted test,
\begin{equation}\label{calc:300e}
\fitmath{.86\linewidth}{\theta_J(x)=\theta(N_{EJ/E}x)\qquad(x\in U_{EJ}^{l_J}).}
\end{equation}
Moreover each ground ordinary midpoint \(C\) is ordinary upstairs at height \(td\), for the trace additive character. This includes the two distinct ordinary groups. In this statement character extension away from the indicated domain is free as in \eqref{calc:270b}.
\end{lemma}
\begin{proof}
Here is the product calculation. We use the two ground companion bases \(1,z\) and \(1,z'\), in their common matrix space. Over \(J\) the two normalized bases scale their second vectors by the same scalar \(\varpi_J^{a_J}/\varpi_F^a\). In the ground coordinates the lifted chain has weights \(0,t\), so each ground matrix has exactly \(t\) times its ground filtered order. For \(x=1+A+Bz\in U_{EJ}^{l_J}\) put \(h=1+A+Bz'\). The two basis summands have distinct valuation parities, so \(2v_J(A),2v_J(B)+t\ge l_J\). In particular \(h\in U_{E'J}^{l_J}\). The difference of the ground uniformizer matrices has grade at least \(v+1\) by Proposition~\ref{calcs:E2.9}. Hence
\begin{equation*}
\fitmath{.987\linewidth}{K=M_h^{-1}M_x\in1+\frP_{2,J}^{l_J+tv}
                              =1+\frP_{2,J}^{a_J}.}
\end{equation*}
For every embedding of \(J/F\) into its normal closure, take the conjugate of this factorization, leaving both ground matrices fixed. The closure is unramified over \(J\) in each step under consideration; its chain gives the same bounds. The product of the \(M_{x_j}\) is the ground multiplier at \(Nx\), since these matrices commute inside \(E\otimes_F J^{\rm nor}\). The product of the \(M_{h_j}\) is the ground multiplier at \(Nh\) in the other field. Thus \(K_F=M_{Nh}^{-1}M_{Nx}\) is a product of conjugates of the \(K_j\) by units of the test field. It has ground grade at least \(\lceil a_J/t\rceil=a\) after subtracting the identity. Likewise \(Nx\in U_E^{\lceil l_J/t\rceil}=U_E^l\).

Every conjugating unit commutes with \(\gamma'\). All terms of degree at least two in the increments of this product have order at least \(2a_J\) upstairs. Since \(2a_J-tm=1\), their trace after multiplication by \(\gamma'\) belongs to the maximal ideal. Both sides in the following congruence are ground elements, so contraction gives
\begin{equation*}
\fitmath{.987\linewidth}{\tr(\gamma'(K_F-I))\equiv
  \Tr_{J/F}\tr(\gamma'(K-I))
                                      \pmod {\pp_F}.}
\end{equation*}
Evaluate the extended testing character on \(M_{Nx}=M_{Nh}K_F\). Its field factor equals the lifted field factor at \(h\) by unramified lifting or \eqref{calc:287a}. Its radical factor equals the lifted radical factor at \(K\) by the congruence and the ordinary trace character. The numerator field label in Proposition~\ref{calcs:E2.9} obeys the same norm law on principal units. This proves \eqref{calc:300e}, with no bound on \(2l_J+tv\). For the midpoint take \(x=1+s\) with \(v_{EJ}s>td/2\). In the norm all symmetric terms of degree at least two have ground grade greater than \(d\), and \(\Tr_{EJ/E}s\) has ground grade greater than \(d/2\). The phase is therefore the trace additive phase at the original \(C\). This also permits any ground extension in \eqref{calc:270b} to be lifted by its full norm pullback.
\end{proof}

\begin{corollary}[Reduction to induced marks]\label{calcs:E3.54}
The signed bijection on scalar orbits holds in the intermediate range
\begin{equation}\label{calc:300f}
\fitmath{.86\linewidth}{m/2<u<2i.}
\end{equation}
\end{corollary}
\begin{proof}
For an induced mark, $3i\le m$ gives
$2i\le\min(m-i,2L_0)$, so this follows from
\eqref{calc:301m}. For a primitive mark $i=m/3$.
After its tame cubic step the same strict inequalities hold at
the scaled indices. We prove descent, including the comparison
of the two relative labels, in Proposition~\ref{calcs:E3.65}.
Thus we first prove the induced statement independently of
\eqref{calc:300f}. In particular it will suffice to descend the whole
interval $r<d\le u$ at once.
\end{proof}

\subsection{Transport of the minimizing characters}

\begin{proposition}[Transport of minimizing labels]\label{calcs:E3.55}
Let \(T=\Ind_{P/F}\chi\) be a chosen induced minimizing test, \(i\) its inducing break, \(L_0=m-2i\). Fix an ordinary presentation \((E,\gamma,\chi_E)\) of its correspondent. Suppose
\(0<u<\min(m,2L_0),\qquad r=(u-1)/2 .\)
For characters of height at most \(r\), there is a distinguished height-preserving bijection \(B_T\) from characters of \(P^\times\) to characters of \(E^\times\) characterized by
\begin{equation}\label{calc:301a}
\fitmath{.86\linewidth}{\Ind_{P/F}(\chi D)\longleftrightarrow
       \tau_{B_T(D)},\qquad B_T(D)|_{F^\times}=D|_{F^\times}.}
\end{equation}
Here \(\tau_\alpha\) changes only the compact field label by \(\alpha\). This uses the actual local rank-two correspondence and does not assert additivity of \(B_T\).
\end{proposition}
\begin{proof}
\proofstep{1}{Recovering the induced character}\hypertarget{proofstep:5808926}{}  We use the rank-two standard match and the common ordinary group comparison of Proposition~\ref{calc:303c}, including its tame case. This avoids a dependence on the existence of a marked quartic at an auxiliary Swan. For any \(\alpha\) of height \(h\le r\), \eqref{calc:268b} gives \(S(\tau_0,\tau_\alpha)=m+h\), including the common-inertia correction at zero. Let \(T'\) be its parameter. Then \(S(T,T')=m+h\). If \(T'|_{W_P}\) were irreducible, the two conjugate twists of this restriction by \(\chi^{-1}\) and \((\chi^\sigma)^{-1}\) would have the same slope, necessarily at least \(L_0\), since their ratio character has that height. Induction would give at least \(2i+2L_0>m+r\). In the split case the two heights sum to \(m+h-2i=L_0+h<2L_0\), and by the same conjugation exactly one is \(h\), the other \(L_0\). This selects a unique \(D\) with \(T'=\Ind(\chi D)\). The central characters give \(D|_{F^\times}=\alpha|_{F^\times}\). Conversely any such \(D\) gives an irreducible induction of Swan \(m\), since \(h<L_0\) leaves its conjugate quotient at height \(L_0\).

For surjectivity fix the restriction on \(F^\times\). Distinct labels \(\alpha\) give distinct types by the ordinary intertwining theorem, or by the standard evaluations at \(\gamma+C\) for \(C\in F\), including \(C=0\). Those arguments and scalars exhaust \(E^\times\) up to multiplication by a scalar. In either totally ramified quadratic \(J/F\), extension at height \(\le r\) is possible precisely for restrictions trivial on \(U_F^{\lceil(r+1)/2\rceil}\). Indeed \(F^\times\cap U_J^{r+1}\) is exactly that subgroup, and characters extend from a subgroup of a finitely generated abelian group to the group. The number of extensions is
\begin{equation*}
\fitmath{.987\linewidth}{[J^\times:F^\times U_J^{r+1}]
       =2q_F^{\,r+1-\lceil(r+1)/2\rceil}.}
\end{equation*}
Thus the injection in each fiber is onto, proving \eqref{calc:301a} with its actual labels at every permitted auxiliary height.
\end{proof}

\begin{proposition}[Standard twists and separated quadratic tests]\label{calcs:E3.56}
In \eqref{calc:301a} impose \(u<m-i\). For each \(Y=\Ind_{P/F}(\chi R)\) of \eqref{calc:253b} put \(D=\det R\) and \(\alpha=B_T(D)\). Compact classes in \eqref{calc:269b} have the same determinant and every signed standard twist as \(Y\) exactly when
\begin{equation}\label{calc:301b}
\fitmath{.86\linewidth}{\omega_\rho=\alpha .}
\end{equation}
These are nonempty fibers of the same size \(2(q-1)q^r\) on the arithmetic and compact sides for each corresponding determinant. For every such pair the full signed rank-two comparison holds at every different depth and, at equal depth, whenever
\begin{equation}\label{calc:301c}
\fitmath{.86\linewidth}{d>\max(u,2u-L_0).}
\end{equation}
In particular this applies in the new range \(\max(m/2,2i,L_0)<u<m-i\), for every induced minimizing test there.
\end{proposition}
\begin{proof}
For a scalar twist \(\mu\), the height of \(\chi\mu_P\) is \(\max(m,2\Sw\mu)-i\ge m-i>u\), as in \eqref{calc:259e}. \cite[4.6]{DeligneHenniart} applied to \(R-1-D\) against this character, then induction in virtual dimension zero, expresses the standard root as the product for \(T\mu,T_D\mu\), where \(T_D=\Ind(\chi D)\). By \eqref{calc:301a} and the ordinary quadratic formula this is the compact expression \eqref{calc:258a} with label \(\alpha\). The determinant of \(Y\) is \((\det T)^2D|_{F^\times}\) and the standard exponents agree. Conversely the determinant fixes the scalar restriction and the standard variations fix the value on all \(\gamma+C\) needed in \eqref{calc:269b}, hence the whole character. Equation \eqref{calc:293a} on the two totally ramified quadratic fields gives the fiber sizes. All pair Swans follow at once from \eqref{calc:249b}.

For \eqref{calc:301c} put \(Z=\chi(T'|_{W_P})^\vee\). At different depths every slope of \(Z\) is \(\max(m,2\operatorname{depth}T')-i>u\): equivalently restrict the isoclinic pair to \(P\), with its break above \(i\). At equal depth the sum of the slopes is \(L_0+d\). If irreducible they coincide; in the split case the conjugation relation in \eqref{calc:271a} forces either two equal heights above \(L_0\), or heights \(d,L_0\) when \(d<L_0\); when \(d=L_0\) both equal \(L_0\). In every case the displayed bound gives smallest slope \(>u\). Induction and 4.6 therefore give the product of the two quadratic pair roots for \(T,T_D\) on the arithmetic side. The compact side gives the products for \(\tau_0,\tau_\alpha\) by \eqref{calc:275a} at different depths and by \eqref{calc:270b}, \eqref{calc:270e} at \(d\ge a,\ d>u\). If \(d<a\), \eqref{calc:267a} and the common-group Tate comparison of \eqref{calc:268b} give the same product at \(d>u\). In the new range of the assertion every equal-depth \(d>u\) is already \(\ge a\).

Both individual quadratic pairs have the signed match by Propositions~\ref{calc:303b}--\ref{calc:303e}, or unramified induction for the unramified inducing field. In fact \eqref{calc:301a} gives the second parameter \(T_D\) exactly. This proves \eqref{calc:301c} without any extension of \(D\) to the unramified quadratic field or any inference from squares.
\end{proof}

\begin{lemma}[Norm matching from shallow minimizing tests]\label{calcs:E3.57}
In the full range of \eqref{calc:301a}, fix \(D=\det R\) and put \(c=\lfloor u/4\rfloor\). The arithmetic minimizing response under a character \(\beta\) of height at most \(c\) is multiplied by \(\beta(b(n))^{-1}\), with \(b(n)\) as in \eqref{calc:301d}. These responses give a canonical bijection of the arithmetic and compact coefficient norm classes at fixed corresponding central character. This includes \(u\ge m-i\); in the range \eqref{calc:301b}, it gives the norm matching inside each determinant fiber.
\end{lemma}
\begin{proof}
We use \eqref{calc:301a}, including when \(u\ge m-i\), put \(c=\lfloor u/4\rfloor\) and \(\eta=\chi/\chi^\sigma\). Normalize the raw trace additive character on \(P\) by \(\psi_P^\circ(x)=\psi_F(\Tr_{P/F}(sx))\), so \(v_P s=-i\). Fix a midpoint \(A\) for \(\eta\) at this character; \(v_P A=-L_0\). At fixed \(D=\det R\) choose a single actual trace \(p\) for the quadratic coefficients of \(R\), with \(v_P p\ge-r\), as permitted in \eqref{calc:293a}. Write \(g\) for its coefficient, \(n=Ng\) of order \(-u\). For any \(\beta\) of height at most \(c\), the arithmetic minimizing response at \(\Ind(\chi\beta^{-1})\) divided by its value at \(T\) equals \(\beta(b(n))^{-1}\), where
\begin{equation}\label{calc:301d}
\fitmath{.86\linewidth}{b(n)=s^2n\,\big(s^2(A^2+pA+n)\big)^\sigma.}
\end{equation}
Indeed Mackey gives the two rank-two factors of \(R\beta\) and \(R\eta\beta^\sigma\) for the raw trace character, with fixed induction constants. For the normalized character the first variation is \(\beta(n)^{-1}\), by the low scalar law at \(2c<u/2\). The second is \(\beta^\sigma(N(g+A))^{-1}\). To see it use the upper quadratic formula as in \eqref{calc:265b} at the same midpoint \(A\) for \(\eta\beta^\sigma\) and \(\eta\), since \(2c<L_0\). The square of the scalar Tate variation evaluates inversely at \(A^2\) and the remaining norm term inversely at \(N(1+g/A)\). Changing back to the raw character contributes the two factors involving \(s^2\).

On characters of height at most \(c\), \(B_T\) in \eqref{calc:301a} is a group isomorphism. If \(m>4i\), identify \(E=P\) as in \eqref{calc:259d}: \eqref{calc:264b} through \((L_0-1)/2\), including its endpoint in \eqref{calc:265a}, gives the identity there. If \(m<4i\), then \(c<i\), and every such \(\beta=\nu_P\) comes uniquely from \(F\) below the inducing break. The compact field has break at least \(i\) by \eqref{calc:259a}, so the same norm isomorphism on truncated units applies there. Since \(c\le\lfloor m/4\rfloor\), \(\nu\circ\det\) is trivial on the ordinary radical of grade \(a\): its determinant increment has ground order at least \(\lceil a/2\rceil>c\). Consequently \(B_T(\nu_P)=\nu_E\). The parity of \(m\) excludes \(m=4i\) for induced \(T\).

On the compact side the corresponding normalized \eqref{calc:263a} equals \(B_T(\beta)(\gamma^2 n_E)^{-1}\) for an actual relative coefficient norm \(n_E\), by the same lower scalar law. Thus there is a unique compact norm class modulo \(U_E^{c+1}\) matching all these normalized signs. Its valuation is \(-u\), since \(v_P b(n)=-2m-u\), \(v_E\gamma=-m\), and the shallow isomorphism respects unramified characters. The norm classes on both sides are in bijection. In fact at two norms \(n_1,n_2\) with relative difference of grade \(k\ge0\), the relative difference of \(A^2+pA+n_1\) and \(A^2+pA+n_2\) has grade \(k+2L_0-u>k\). Hence \eqref{calc:301d} preserves the first differing unit grade, including the leading residue. The two norm shells have the same finite size modulo \(U^{c+1}\), proving surjectivity. The coefficient-class conclusion is independent of choices of ordinary representatives since the normalized responses characterize it. For a prescribed compact central character of height at most \(r\), \eqref{calc:293a} realizes every such norm class. In the range \eqref{calc:301b} this gives the canonical norm matching inside each of its determinant fibers.
\end{proof}

\subsection{Uniqueness and variation at a fixed central character}

\begin{proposition}[Uniqueness at an induced minimum]\label{calcs:E3.58}
Keep the full range \(0<u<\min(m,2L_0)\) of \eqref{calc:301a}. At fixed determinant \(D\) the signed minimizing values distinguish every arithmetic class \(R\) of \eqref{calc:253b}. In particular in \eqref{calc:301b}, if a match at all minimizing tests exists, it is unique in both directions.
\end{proposition}
\begin{proof}
Suppose two arithmetic inputs with determinant \(D\) have identical minimizing roots. Equation \eqref{calc:301d} puts them in the same coefficient norm class. By \eqref{calc:293a} use the same actual \(g\) over \(P\), and put \(K=P[g]\). The quotient \(\vartheta\) of their two field labels is trivial on \(P^\times U_K^{r+1}\). Normalize each minimizing response by its value at \(T\). For a character \(\beta\) of any height \(h\le r\) choose its ordinary midpoint \(z\) at \(\psi_P^\circ\). At positive height all \(z\) of order \(-h\) occur. Put \(t=(sz)^\sigma/s\); this is a midpoint for \(\beta^\sigma\). Then \(A+t\) is ordinary for \(\eta\beta^\sigma\) at its midpoint since \(h<L_0\). In the two Mackey factors the lower formula \eqref{calc:287c} and upper formula \eqref{calc:265b} give the inverse value of \(\vartheta\) on
\((1+z/g)\,(g+A+t)/(g+A).\)
Only field arguments survive on dividing the two inputs. All determinant factors, scalar norm evaluations, and raw/normalized additive scalings cancel. Write \(N_0=A^2+pA+n\). The elementary identity
\begin{equation}\label{calc:301e}
\fitmath{.86\linewidth}{\frac{g+A+t}{g+A}
     =\frac{N_0+tA}{N_0}\left(1+\frac{z'}{g}\right),
     \qquad z'=\frac{nt}{N_0+tA},\qquad
                   v_P(z')=v_P(z)+2L_0-u}
\end{equation}
follows from \(1/(g+A)=(A+n/g)/N_0\). Here \(v_P(N_0)=-2L_0\), and \(v_P(t)>-L_0\), so the gain \(2L_0-u\) is positive for every height. Thus \(\vartheta(1+z/g)\vartheta(1+z'/g)=1\). For integral \(z\) the first factor is already one, since \(v_K(z/g)\ge u\ge r+1\). Induction on \(h=1,\ldots,r\) proves it is one for every \(v_Pz\ge-r\). Every unit of \(K\) is a scalar unit times such an element, by the basis \(1,1/g\) and opposite valuation parities. Hence \(\vartheta\) is unramified, at most quadratic. In the absolute value at the marked test its low field argument \(g\) has odd valuation and the high argument \(g+A\) has even valuation. Equality of the marked roots forces \(\vartheta(g)=1\), killing the last ambiguity. This proves arithmetic separation. On the compact side \eqref{calc:263a} and Proposition~\ref{calcs:E2.8} already give separation at fixed central character. In \eqref{calc:301b} equality of the standard data determines the arithmetic and compact determinant fibers in both directions via \eqref{calc:301a}.

More precisely, for any two field labels at the same coefficient and determinant the quotient of their normalized arithmetic profiles at the test above is the inverse value of \(\vartheta\) on \((1+z/g)(1+z'/g)\), with \(z'\) given by \eqref{calc:301e}. Formula \eqref{calc:301d} matches the coefficient norm and \eqref{calc:301e} gives uniqueness. Existence still requires the normalized responses to be realized by one compact field character under the test map \eqref{calc:301a}, and the absolute marked sign.
\end{proof}

\begin{proposition}[The full test-label law]\label{calcs:E3.59}
In \eqref{calc:301b}, including \(u>2i\), the map \(B_T\) is a group isomorphism on the whole group of characters of height at most \(r\). Put \(B\) a true raw midpoint of \(\chi\), \(s=B/(B-B^\sigma)\), \(H=B/s^2\), and \(\ell(a+bB)=a+b\gamma\) for \(a,b\in F\). If \(z\) is a midpoint of \(\beta\) on \(U_P^{c+1}\) at \(\psi_P^\circ\), the value on every \(w=a+bB\ne0\) is
\begin{equation}\label{calc:301f}
\fitmath{.86\linewidth}{\frac{B_T(\beta)(\ell w)}{\beta(w)}
       =\psi_F\!\left(N_{P/F}(s z)\frac{ab}{N_{P/F}w}\right)
       =\psi_P^\circ\!\left(\frac{z^2}{H}\frac{\delta w}{w}\right),
 \qquad \delta(a+bB)=bB.}
\end{equation}
The induced displacement of its midpoint on \(U_E^{c+1}\) is
\begin{equation}\label{calc:301g}
\fitmath{.86\linewidth}{z\longmapsto\ell(z+z^2/H)
                       \pmod{\pp_E^{-c}}.}
\end{equation}
These statements apply to arbitrary characters of \(P^\times\) of the indicated height, including characters which do not descend from \(F\).
\end{proposition}
\begin{proof}
Here is a direct proof at all field arguments. For \(b\ne0\) write \(C=a/b\), \(h=\max(0,-v_F C)\) (allow zero), \(M=\max(m,2h)-i\). Take a ground twist \(\mu\) ordinary at \(C\), trivial at nonnegative order. Its pullback times \(\chi\) has height \(M\ge m-i>u\). It is ordinary on the ideal of grade \(M-r\). On this ideal \(\chi\) is ordinary at \(B\), and the norm character from \(\mu\) has phase \(\psi_F(C(\Tr t+Nt))\): the trace has ground grade at least \(\lfloor(M-r+i+1)/2\rfloor>h/2\), and \(v_F Nt\ge M-r>h/2\). For the trace, separate \(2h<m\) and \(2h>m\), using \(r<m/2\); for the norm use \(r<(m-i)/2\) and \(i\le m/3\). Thus a raw midpoint on this ideal is \(B+C+a_0\), where
\(\psi_F(\Tr(a_0t))=\psi_F(CNt),\qquad v_P t\ge M-r.\)
The norm phase here is additive. Its cross term
\(C\Tr(t t'{}^\sigma)\) has ground order at least
\(M-r+\lceil i/2\rceil-h>0\), using
\(M-h\ge(L_0+1)/2\) and \(2r<m-i\).
Thus trace duality supplies \(a_0\). On the smaller ideal
of grade \(M-c\) the phase is trivial since
\(M-h\ge(L_0+1)/2>c\). The raw additive conductor then gives \(a_0/(B+C)\in\pp_P^{c+1}\). The rank-one variation of \(\chi\mu_P\) by \(\beta\) evaluates inversely at \(B+C+a_0\); a midpoint on this ideal suffices modulo relative grade \(r+1\). The compact standard variation under label change evaluates inversely at \(\gamma+C\). Equality by \eqref{calc:301a} gives \(B_T(\beta)(\gamma+C)=\beta(B+C+a_0)\) for all bounded \(\beta\). This simultaneously proves multiplicativity in \(\beta\) at all nonscalar field arguments. On ground scalars it holds by \eqref{calc:301a}. Applying the ordinary law of \(\beta\) at the increment \(a_0/(B+C)\), then putting \(t=sz/(B+C)\) in the trace pairing (its grade is \(\ge M-r\)), proves the first phase in \eqref{calc:301f}. Integral \(C\) also follows directly since \(B+C\) and \(\gamma+C\) differ from their zero-centre values by relative grade at least \(m\).

For the second equality the exact quadratic trace computation in \eqref{calc:298u} has relative error of grade at least \(i\), from the conjugation ratios of \(B,z,w\). Its absolute error is positive here because \(i+L_0-2r>0\), even when \(r\ge i\). On \(w=1+t,\ v_Pt\ge c+1\), replacing the logarithmic derivative by \(\delta t\) costs positive order since \(L_0-2r+2c+2>0\). Further \(\delta t\) can be replaced by \(t\) in the phase. Their difference is an integral ground scalar by parity, and
\begin{equation*}
\fitmath{.987\linewidth}{\Tr_{P/F}(s z^2/H)
 =\frac{(Bz-(Bz)^\sigma)(Bz+(Bz)^\sigma)}{(B-B^\sigma)^3}}
\end{equation*}
has quadratic order at least \(m-i-2r>0\). Both numerator factors gain at least \(i\) relative to \(Bz\) because \(v_P(2)\ge i\).

For clarity about transport when \(r\ge i\), put \(q_0=\lfloor m/4\rfloor\), \(a_0'=(m+1)/2\). The quadratic standard norm comparison \eqref{calc:103c} and the trace comparison in \eqref{calc:296b} give relative norm precision \(q_0+1\) over \(F\) and \(v_F(\Tr\gamma-\Tr B)\ge-\max(i,q_0)\). The trace bound follows by restriction to \(U_F^{q_0+1}\) since \(i\le m/3\). For the affine isometry, reducing the square of \(\varpi^{a_0'}B\) now gives relative product precision at least \(\min(L_0,2q_0+2,m-2q_0)>r\) in quadratic grades. The normalized additive characters on \(V=a'+b'B\) have arguments differing by \(b'(\Tr\gamma-\Tr B)\); this is in \(\pp_F\) when \(v_PV\ge-r\), by the same inequalities. Transporting the phase at \((z+z^2/H)t\) consequently gives \eqref{calc:301g}. The two formulas are independent of the choice of midpoint representative by their character interpretation.
\end{proof}

\begin{lemma}[Centre fibers and variation of the field label]\label{calcs:E3.60}
In the range \eqref{calc:301b}, the arithmetic and compact normalized minimizing responses have the same variation under every height-at-most-\(c\) change of a height-at-most-\(r\) test, with common evaluation \eqref{calc:301h}. For inputs with the same determinant and coefficient norm class, changing the quadratic field label changes the normalized response by evaluation at the common argument \eqref{calc:301i}. These identities determine the centre fibers and the effect of field-label changes; the absolute marked value still requires calibration.
\end{lemma}
\begin{proof}
In \eqref{calc:301b} take the minimizing test associated to \(\chi\beta^{-1}\). Fix an ordinary quadratic coefficient \(g\) for \(R\) at \(\psi_P^\circ\), and write \(K=P[g],\ p=\Tr g,\ n=Ng\). Put \(q(z)=z+z^2/H,\ g_*=q(g),\ p_*=\Tr g_*,\ n_*=Ng_*\). A compact coefficient \(G\) may be chosen with trace \(\ell p_*\) and norm \(\ell n_*\). For every test centre \(z\) of height at most \(r\), put \(t=(sz)^\sigma/s, X=\ell q(z)\). When the test is further changed from \(\beta\) to \(\beta\beta_0\), \(\Sw\beta_0\le c\), the arithmetic and compact normalized response variations are equal. More explicitly their common inverse evaluation is given by
\begin{equation}\label{calc:301h}
\fitmath{.86\linewidth}{B_T(\beta_0)\big(\gamma^2 N(G+X)\big)
   =\beta_0\!\left(s^2 N(g+z)\,[s^2 N(g+H+t)]^\sigma\right).}
\end{equation}
Thus the arithmetic/compact discrepancy normalized at the marked test descends to the entire finite group of compact centre classes \eqref{calc:295c}; it has no additional dependence on a choice of character representing a centre.

To check the coefficient, \(H=(B-B^\sigma)/s\) is a midpoint of \(\eta\): for \(v_P t>L_0/2\), the conjugation increment gains \(i\), reaches the ordinary subgroup of \(\chi\), and the denominator error has grade \(2v_Pt+i>m-i\), as in \eqref{calc:296a}. The compact determinant \(B_T(D)\) permits trace \(\ell p_*\) by \eqref{calc:301g}, since \(p_*=q(p)-2n/H\) and \(v_P(2n/H)\ge i+L_0-u>0\). The desired norm follows from \eqref{calc:301h} at zero, proved directly below, and \eqref{calc:301d}. The norm has odd valuation \(-u\) since \(u/2<L_0\), so the polynomial defines the requisite quadratic field. Existence of the reference label follows from \eqref{calc:293a}.

For \eqref{calc:301h}, the variation at \(R\beta\) uses the coefficient \(g+z\); it is the lower quadratic variation at a twist of height at most \(c\). Take a true midpoint for \(\beta\) initially. At \(R\eta\beta^\sigma\) use the common midpoint \(H+t\) of the high scalar before and after the further twist. The same upper formula as in \eqref{calc:301d} gives the right side including raw additive scalings. On the compact side \(B_T\) is multiplicative and \eqref{calc:301g} supplies the centre. Changing a compact true midpoint by grade \(\ge-c\) leaves its coefficient norm class through grade \(c\) unchanged: the linear norm error has relative grade at least \(u-r-c\ge c+1\), and the quadratic error at least \(u-2c\ge c+1\).

To compare the two arguments, set \(v=B/B^\sigma\). Then \(H^\sigma=vH,\ t^\sigma=-vz,\ s^\sigma=-s/v\). In the conjugated high norm, divide out \(v^2\) and use
\(v^{-2}N(g+H+t)^\sigma=(H-z)^2+(p^\sigma/v)(H-z)+n^\sigma/v^2.\)
Its ratio to \(N(g+H+z)\) lies in \(U_P^{r+1}\). Indeed the two dominant scalar arguments differ relatively in grade at least \(v_P(2)+L_0-r>r\). The trace coefficient changes by grade at least \(-r+i\), and the norm coefficient by grade at least \(-u+i\), using the quadratic conjugation bound. After division by the dominant squared scalar these cost relative grades at least \(L_0-r+i>r\) and \(2L_0-u+i>r\). The scalar \(v^2\) cancels with the conjugated additive scaling. Finally
\((g+z)(H+g+z)=H(g_*+q(z))+2gz .\)
The last term has relative base order \(\ge v_P(2)+L_0-r>r\), so its norm correction is invisible. Since \(s^4H^2=B^2\), the arithmetic argument is congruent to \(B^2 N(g_*+q(z))\) modulo \(U_P^{r+1}\). Formula \eqref{calc:301f} is trivial as a discrepancy at \(\beta_0\): the ground order of its exponent is at least \((L_0+1)/2-c>0\), by parity in \(a+bB\). Transporting through \(\ell\), whose product precision is \(>r\), now gives \eqref{calc:301h}, including its coefficient assertion at zero. A compact centre class determines a coset modulo height-\(c\) character twists because \(B_T\) is a filtered group isomorphism. This proves descent of the normalized discrepancy.

One may moreover work with a single arithmetic field-label representative for each \(D,n\). The transfer \(j:a+b g_*\mapsto\ell a+(\ell b)G\) is additive and preserves products to relative field grade \(>2r+1=u\) by the quadratic equation, the preceding precision of \(\ell\), and the opposite valuation parities. In particular it identifies the compact and arithmetic groups \(U^1/(U_{\mathrm{base}}^1 U^{r+1})\). For two arithmetic labels at that coefficient the inverse ratio of their normalized responses, using their label quotient \(\vartheta\), is
\begin{equation}\label{calc:301i}
\fitmath{.86\linewidth}{\vartheta\!\left((1+z/g)(1+t/(H+g))\right)
                =\vartheta(1+q(z)/g_*).}
\end{equation}
For the equality expand \((g+z)(H+g+t)\). Compared to \(H(g_*+q(z))\), the errors are \(g(z+t)\) and \(z(t-z)\). Both \(z+t\) and \(t-z\) have order at least \(v_Pz+i\), since \(s^\sigma/s=-B^\sigma/B\), conjugation gains \(i\), and \(v_P(2)\ge i\). The first relative base error has order at least \(L_0-r+i>r\). The second error after division by \(H\) has absolute order at least \(L_0-2r+i>0\); relative to \(g_*+q(z)\) its base order exceeds \(u/2\). Thus the full field labels ignore both. The compact field-label change corresponding under \(j\) has exactly the same effect by \eqref{calc:295d} at \(X\). It follows that the sole normalized existence test per determinant and coefficient norm is whether the discrepancy for one reference is a character under the compact rational law \eqref{calc:295b}. The absolute marked value must also be calibrated; \eqref{calc:295a}'s tensor self-duality argument has not been used outside the tensor range.
\end{proof}

\begin{lemma}[The field label at even valuations]\label{calcs:E3.61}
In the induced setup of \eqref{calc:301a}--\eqref{calc:301b}, assume \(u\le L_0=m-2i\). The correction \(\mathcal D\) defined by \eqref{calc:298v} with \(G=M_g\) is trivial on all even-valuation arguments, and replacing \(g_*\) by \(g\) there does not change the field-label value. On odd valuations the correction is \(\psi_P^\circ(-n/H)\), equal to one for \(u<L_0\) and determined by the residue of \(n/H\) at equality.
\end{lemma}
\begin{proof}
\proofstep{1}{The correction at \(u\le L_0\)}\hypertarget{proofstep:5832924}{}  Keep \eqref{calc:301a}, \eqref{calc:301b}, with \(T=\Ind_{P/F}\chi,\ L_0=m-2i,\ u=2r+1\), and use the ordinary formulas on the two sides. Write \(Y=\Ind_{P/F}(\chi R),\ D=\det R\), and \(K=P[g]\) for the quadratic type field of \(R\) with coefficient \(g\), trace \(p\), norm \(n\) and field action \(\xi\). All normalized additive characters have conductor ideal the first prime. We use \(s,H,\ell,\eta\) as in \eqref{calc:301f}--\eqref{calc:301i}, so \(H=B/s^2\) has height \(L_0\) and is a midpoint of \(\eta=\chi/\chi^\sigma\).
As \(i\le m/3\), we have \(L_0\ge i\). We use the single transfer \(j:g_*\mapsto G\) of \eqref{calc:301i} throughout.
Put \(G_0=M_g\) in the basis \(1,g\). In
\eqref{calc:298v} use \(G_0\) for \(G\).
Here \(G_0^2/H\) has order \(L_0-u\ge0\). Thus the
product error in the logarithmic derivative, of order
at least \(i\), disappears under the trace pairing.
Thus \(\mathcal D\) is multiplicative for every \(r\) in this range.

It is trivial on elements of even valuation. Indeed \(G_0^2/H\) has positive
shift for \(u<L_0\), and at equality it is scalar modulo positive
shift by \(g^2=pg-n\). In the latter case write the multiplier as a
base scalar times a unit. In the basis of \eqref{calc:298v} the off-diagonal
shifts of the unit are positive and the diagonal entries \(a,a+bp\)
have the same residue. Since \(\delta\) preserves the filtration,
the two residues of the logarithmic derivative in the trace agree
and sum to zero, also for the scalar factor.
Moreover \(v_K(g_*/g-1)=2L_0-u\ge u\). In even valuation the odd
summand is at least one grade deeper, so replacing \(g_*\) by \(g\)
does not affect the label, which kills \(U_K^{u+1}\).

Since \(v_K g=-u\) is odd, it suffices to compute the
correction at \(g\). We have
\[
 G_0=\begin{pmatrix}0&-n\\1&p\end{pmatrix},\qquad
 \tr(G_0\delta G_0)=-\delta n+p\,\delta p.
\]
The term \(p\,\delta p/H\) has order at least
\(L_0-2r>0\). Moreover \(n-\delta n\) lies in \(F\)
and has \(P\)-order at least \(-u\). That order is even
if finite, hence strictly greater than \(-u\).
Dividing by \(H\) leaves positive order. Consequently
\(\mathcal D(M_g)=\psi_P^\circ(-n/H)\).
This is also the value at \(g_*\), since \(g_*/g\)
is principal.
\end{proof}

\section{Minimizing signs and inversion for induced marks}\label{sec:group-E3.62}\runningguide{Part \thepart\quad\S\thesection\qquad Minimizing signs and inversion for induced marks}

We combine the scalar comparison with the signs obtained at
the minimizing tests. The induced calculation is also the input
for descent at a primitive minimum.

\subsection{Signed comparison at an induced mark}

\begin{proposition}[Signed correspondence at an induced minimum]\label{calcs:E3.62}
In \eqref{calc:301b} put \(L_0=m-2i\), \(w=u-L_0\). Throughout
\begin{equation}\label{calc:301j}
\fitmath{.86\linewidth}{0<u<m-i=L_0+i,\qquad w<i,}
\end{equation}
at the fixed minimizing test there is a unique bijection preserving every signed minimizing value, the determinant, and the signed comparisons \eqref{calc:301b}, \eqref{calc:301c}. Both inputs in the second Mackey factor carry the actual conjugation from the induction; a shallow restriction of \(R\) from \(F\) is unnecessary.
\end{proposition}
\begin{proof}
Write \(x\) for the centre of \(\beta\), \(t=(sx)^\sigma/s\), and put \(Z=1+q(x)/g_*\), \(A(x)=B^2N(g_*+q(x))\). Pull a reference compact field label back under \(j\) from \eqref{calc:301i} and put \(\Theta=(\xi_N\circ j)/\xi\), with \(\xi\) the arithmetic label at \(g\). Keep the matrix \(G_0=M_g\) and weighted basis of \eqref{calc:298v}, and set
\begin{equation*}
\fitmath{.987\linewidth}{\mathcal D(M)=\psi_P^\circ\!\left(H^{-1}\tr
                          (G_0^2 M^{-1}\delta M)\right).}
\end{equation*}
This is a quadratic character on \(K^\times\): the product error after taking the trace has order at least \(i-w>0\), and doubling the phase has order at least \(v_P(2)-w>0\). Its scalar restriction is \(\Delta_D\) from \eqref{calc:301f}, since \(v_P(2n/H)>0\).

Divide each signed minimizing response by its value at the marked test. The resulting arithmetic/compact quotient is
\begin{equation}\label{calc:301k}
\fitmath{.86\linewidth}{\Theta(Z)\,\Delta_\beta(A(x))\,
       \psi_P^\circ(2t)\,\eta\!\left(N(1+t/(H+g))\right)^{-1}.}
\end{equation}
Indeed the lower variation of \(R\) at \(x\) and the upper variation of \(R\eta\) at \(t\) have additive phases \(2x,2t\). For the latter apply the upper formula at \(H+t\) and \(H\), using the odd-height Tate quotient for \(\eta\beta^\sigma/\eta\). Its scalar squares combine the two norm terms involving \(\eta\) into the norm in \eqref{calc:301k}. The compact variation has additive phase \(2q(x)\), and \(2x^2/H\) has positive order. The arithmetic field arguments combine by \eqref{calc:301i}, and its scalar evaluation, including the two raw additive scalings, combines by \eqref{calc:301h}'s congruence through grade \(r+1\). The compact label and scalar evaluation then give the indicated \(\Theta,\Delta\) terms. True midpoints can be used first; a changed compact midpoint on grade \(c+1\) is sufficient in the lower quadratic formula, as in \eqref{calc:298j} (the two ordinary linear phases cancel and the norm error has relative grade \(>r\)). Equivalently one can use \eqref{calc:301h} for changes of test within each centre fiber.

We use two matrix identities. The first reduces
\eqref{calc:301k} to \((\Theta\mathcal D)(M_Z)\).
The second gives the signed quotient at the mark. We derive both in the proof
of Proposition~\ref{calcs:E3.64}, before applying the
comparison to any other test. The bounds needed here are
\begin{equation*}
\fitmath{.987\linewidth}{L_0\ge i,\quad u\le L_0+i-1,\quad L_0>r,\qquad
          i+L_0-u>0,\qquad v_P(2)\ge i .}
\end{equation*}
In particular \(H\) has odd height \(L_0\) and \(H+t\) is still the ordinary coefficient of \(\eta\beta^\sigma\) on the scalar Tate shell at \((L_0+1)/2\), since \(c+1\le(L_0+1)/2\). To see the midpoint independence in \eqref{calc:301k} explicitly, a change \(z\mapsto z+d\), \(v_P d\ge-c\), alters the low norm by relative order at least \(u-r-c\) from the linear term and \(u-2c\) from the square. For the lower variation of a height-\(r\) character one must retain any visible norm change. In the response
\(\psi_P^\circ(2z)\ \xi(1+z/g)^{-1}\ \beta(N(g+z))^{-1}\)
the change of the field argument is \(1+d/(g+z)\), of field grade at least \(u-2c\ge r+1\). Its ordinary field value supplies the phase of \(\Tr(gd/(g+z))\). The change of the last factor uses the ordinary \(\beta\) at \(z\), since \(u-r-c\ge c+1\), and supplies the phase of \(z\Tr(d/(g+z))\) in the denominator. The quadratic error in that phase has order \(u-2c-r>0\). Their sum is exactly \(2d\). This argument applies over the compact quadratic base as well. It avoids regarding all norm changes through height \(r\) as trivial.

We explain how the first identity determines the label. The matrix error in \eqref{calc:298v} needs only \(i-w>0\), since \(G_0^2/H\) has order \(-w\). For the determinant log derivative each error \(\delta(ab)-a\delta b-b\delta a\) gains \(i\) over the product of the two entries, and the two weighted orders add with zero net shift in a determinant. The exact formula \(\delta z=s(z-z^\sigma)\) proves this bound and \(\delta z-z\in F\). Thus \(\mathcal D\) is quadratic, its scalar value is \(\Delta_D\), and the product \(\Theta\mathcal D\) is trivial on scalars. The map \(x\mapsto x+x^2/H\) is an isometric bijection of the ball of order \(\ge-r\), by successive substitution with gain \(L_0-r\). Together with scalars the resulting \(Z\)'s exhaust the principal units by the valuation basis. Equations \eqref{calc:301g}, \eqref{calc:301h} make the discrepancy constant on the fibres of \eqref{calc:295c}. This proves triviality of the product on the kernel before descent to the quotient, even when neither character separately has this property. The multiplication precision of \(j\) in \eqref{calc:301i} then transports this character to the compact side. Changing the compact label by its inverse gives \(\xi_N\circ j=\xi/\mathcal D\) on units, including the prescribed scalar restriction. Extend first by either allowable value on odd valuation, choosing the one giving this identity there. Indeed the ratio after pullback is now trivial on units and on base scalars and thus factors through valuation modulo two.

It remains to fix the absolute marked root. With that extension the arithmetic/compact quotient at the mark equals
\begin{equation*}
\fitmath{.987\linewidth}{\psi_P^\circ(2p-p_*)\,
             \eta(1+p/H+n/H^2)^{-1}\mathcal D(M_{g_*})^{-1}.}
\end{equation*}
For the arithmetic expression use \eqref{calc:253d} at the mark, the ordinary value of \(R\), and the upper formula for \(R\eta\). The induction constants give \(\lambda_{P/F}^4=1\) and \(w_{\rm raw}(\eta)^2=1\); the combined scalar is \(D(s)^{-2}D(H)^{-1}=D(B)^{-1}\). On the compact side \(B_T(D)(\gamma)=D(B)\) by \eqref{calc:301f}.

For this formula the two field factors in the denominator on the arithmetic side multiply to \(\xi(g)\xi(H+g)=D(H)\xi(g_*)\), and \(s^2H=B\). The raw square is one since conjugation takes \(\eta\) to its inverse and fixes the raw character, and \(\eta(-1)=1\). The calculation after \eqref{calc:301n} gives equality
for the extension \(\xi_N\circ j=\xi/\mathcal D\) itself.
Indeed the two extensions at the fixed central character
differ by the unramified quadratic character of the compact
coefficient field. This character is trivial on \(E^\times\).
For every minimizing test the low field argument \(G+X\)
has intrinsic valuation \(-u\), since \(v_E X\ge-r\) and
\(2r=u-1\). By \eqref{calc:267a} and the low scalar formula
the other extension therefore negates \emph{every} minimizing
value at once and leaves the standard factors \eqref{calc:258a}
unchanged. At \(u=1\) all the variations have height zero
and one takes \(X=0\). Equivalently, by \eqref{calc:255c}
and \eqref{calc:257a} this is the ground unramified
quadratic twist of the quartic, since the field transfer
preserves valuation and the quartic field is totally
ramified. On the arithmetic side the same twist modifies
the inducing representation in \eqref{calc:253b} by
the unramified quadratic character of \(P^\times\).
On either side this multiplies a quadratic test factor by
\((-1)^S\), where \eqref{eq:ball} gives odd pair Swan \(S\)
exactly at the minimizers. The norm injection \eqref{calc:301d}, the recovered unit character and \eqref{calc:301a} give the inverse at this mark. In particular \(p_* -p=(p^2-2n)/H\) has trivial phase by \eqref{calc:301g} and \(v_P(2n/H)>0\). For \(u\le L_0\), Lemma~\ref{calcs:E3.61} gives
\(\mathcal D(M_{g_*})=e_0=\psi_P^\circ(-n/H)\).
Putting \(b=p/H+n/H^2\), we have
\(v_P(p/H)\ge L_0-r>L_0/2\) and \(v_P(n/H^2)\ge L_0\).
Hence the ordinary value of \(\eta(1+b)\) is
\(\psi_P^\circ(p+n/H)\). The first two factors of the marked
quotient thus give \(e_0\), as does \(\mathcal D(M_{g_*})\)
since \(g_*/g\) is principal. The quotient is one, so there
is no further sign to choose in this range.
\end{proof}

\begin{proposition}[All tests in the induced intermediate range]\label{calcs:E3.63}
The signed comparison in \eqref{calc:301j}
extends to every rank-two test on scalar orbits in the range

\begin{equation}\label{calc:301l}
\fitmath{.86\linewidth}{T=\Ind_{P/F}\chi,\quad L_0=m-2i,\qquad
0<u<m-i.}
\end{equation}
\end{proposition}
\begin{proof}
Here the induced description \eqref{calc:253b} is intrinsic at the chosen test. Different depths and \(d\ge m\) are already covered by \eqref{calc:301c},
since \(2u-L_0<m\) by \(u<m-i\). We may therefore take
\(r<d<m\). In particular the quadratic algebra used in
\eqref{calc:300b} is \'etale throughout this step. A double root
would give \(c=H/4\) of height \(L_0+2v_P(2)\ge m\). In \(Z=\chi(T'|_{W_P})^\vee\) the heights for \(d<L_0\) are \(d,L_0\), and for \(d\ge L_0\) both are \((d+L_0)/2\), as in \eqref{calc:271a} by its conjugation argument. In particular all exceed \(u/2\). We explain precisely how to use \eqref{calc:300a}--\eqref{calc:300c} for an arbitrary inducing-field label in place of a ground scalar.

First take odd tame steps as in the proof following
\eqref{calc:284a} to make \(T',R\) dihedral. Here \(R\)
is over \(P\). The map
\(F^\times/F^{\times3}\to P^\times/P^{\times3}\)
is an isomorphism, since the residue fields coincide,
the valuation index is two and cubing is bijective on
principal units. Thus a totally ramified tame cubic used
over \(P\) can be taken by scalar extension from \(F\),
up to conjugation. The same is true for the unramified
cubic. Use further totally ramified cubic steps as needed
so there is an integer \(b\) strictly between \(u/2\) and \(\min(d,L_0,(m-i)/2,m/2)\) in the scaled heights. Choose it so that \(2b+1<\min(m-i,2L_0,m)\), possible since all gaps before scaling are strictly positive. Here and in the calculation use heights on this base. Present the two Weil and compact quadratic tests at the same coefficients as their true lifts. For each character \(\beta\) on the inducing field of height \(b\), the first changed quadratic test is \(\Ind(\chi\beta)\), with actual compact label \(B_T(\beta)\) by \eqref{calc:301a}, now applied with the auxiliary low Swan \(2b+1\). Equations \eqref{calc:301f}, \eqref{calc:301g} apply there too; their proof only needs the auxiliary Swan \(<m-i\) in the split range. Thus its centre is \(\ell q(z)\) on the ordinary midpoint and its full discrepancy at each argument is \(\psi_P^\circ((z^2/H)\delta v/v)\). The signed dihedral quadratic comparison applies to this changed test and the fixed \(T'\), including after unramified extensions.

We use the high-coefficient polynomial \(P_X\), midpoint \(C\), auxiliary quadratic algebra and character \(\Phi\) of \eqref{calc:300b} with this \(Z\). Varying the arithmetic test gives precisely \(w_P(Z\beta)/w_P(Z)\), by the projection formula, including the raw additive scaling. Thus \eqref{calc:300b} is the same scalar identity, valid for all residue extensions and all midpoint units. On the compact side \eqref{calc:300e} supplies unramified norm compatibility on \(U_E^{d-b}\) for the different groups because \(d-b\ge a-v\); for common groups use the label quotient. The product precision of \(\ell\) is \(>b\) by \eqref{calc:301f}'s auxiliary bound, so \(2(d-b)+\operatorname{precision}(\ell)>d\). The high coefficient and auxiliary eigenvalues have heights strictly greater than \(b\). For the derivative interpolation its only extra error exponent is \(i+L_0+d-3b>0\), since \(2b<m-i=L_0+i\) and \(d>b\). The filtered determinant, norm and Vandermonde arguments of \eqref{calc:300a}--\eqref{calc:300c} now apply unchanged, with \(R\) directly over \(P\). The arithmetic normalized factor is \(D(s)^{-2}\psi_P^\circ(2p)\Lambda(f(e/X))^{-1}\xi(P_X(M_g))^{-1}\), by induction and the unequal-slope formula. The compact normalized factor uses \(B_T(D)(\gamma)=D(B)\) and the label \(\xi/\mathcal D\) on the even-valuation field argument, by \eqref{calc:301j}. Formula \eqref{calc:300c} identifies these two factors since \(D(B)=D(s)^2D(H)\). The squared quadratic prefactors agree.

For descent the norm compatibility can be checked at each successive tame step \(J/F\). Write \(\beta_J=\beta\circ N_{PJ/P}\). The restriction of \(\Ind(\chi\beta)\) is \(\Ind(\chi_J\beta_J)\). By \eqref{calc:287a} or unramified lifting, the resulting label \(B_{T_J}(\beta_J)\) is \(B_T(\beta)\circ N_{EJ/E}\) on principal units. They agree on \(J^\times\) by \eqref{calc:301a} and transitivity; the only possible discrepancy is an unramified quadratic sign. At \(\gamma\) the compact relative standard value is the inverse label evaluation. On the arithmetic side the ratio of standard values of \(\chi_J\beta_J\) and \(\chi_J\) is the ground ratio to the power \([J:F]\), by induction and \cite[4.9]{DeligneHenniart} against the tame permutation minus its degree and \(\beta-1\), since \(m-i>r\). This fixes the value on \(\gamma\), of odd quadratic valuation, proving the full label norm law, also for \(\beta=D\).

The true restricted relative inputs use the ground coefficients \(g,G\) at the trace additive characters by \eqref{calc:287a}; the raw midpoint \(B\) of \(\chi_J\) can be kept by the ordinary tame norm calculation. The upstairs affine substitution still sends \(B\) to \(\gamma\), so the ground trace and norm of \(g_*\) map to the exact trace and norm of \(G\). In particular the true compact restriction and the matched upstairs input have a common coefficient and determinant. Their normalized minimizing values agree at all embedded ground centres: apply 4.9 to the two Mackey variations at \(R,R\eta\) against \(\beta-1,\beta^\sigma-1\), respectively, and to the compact variation at \(\rho\) against \(B_T(\beta)-1\). Their high slopes are \(u/2,L_0,u/2\), all greater than \(r\), so the normalized variations are raised to the extension degree. A ground midpoint on \(U_E^{c+1}\) is valid on the upstairs centre subgroup by trace and the higher terms of the tame norm. This argument applies successively in the tower.

For the nonminimizing test the high arithmetic input \(Z\) over \(P\) and the compact scalar \(\theta\) over \(E\) both have smallest slope \(>u/2\). Hence 4.9 raises the normalized ratios for true restrictions to the odd tower power (induction in virtual dimension zero). The midpoint \(C\) of \(\theta\) persists by \eqref{calc:300e}, or by \eqref{calc:287a} on common principal units. Any tame difference of common-group extensions has no effect, by 4.9 against that difference and the low input minus two. Replacing the true upstairs low compact input by the matched one changes the high answer by its label ratio at \(1+G/C\), i.e. modulo scalars at \(1+Y/G\) for \(Y=-N(G)/(C+\Tr G)\). This is an embedded ground minimizing centre because \(v_EY=d-u\ge-r\). The label ratio there is one by the agreement of normalized minimizing values and \eqref{calc:295d}.

One may first remove the unramified and prime-to-two tame parts of \(D\). Their square roots are tame/unramified characters of \(P\) coming by norm from \(F\), since the residue norm is squaring on the odd group of residue units and a norm uniformizer has ground valuation one. Moving such a scalar twist to the test preserves the minimal locus and the matched compact class: \eqref{calc:301a}, \eqref{calc:301f} commute with this multiplication, and the signed minimizing characterization \eqref{calc:301j} is unique. The normalized ratios are then two-primary by 4.2. Their equality upstairs descends since the tower degree is odd. Equation \eqref{calc:249b} gives the pair exponents and the Euler factors are one. Finally the signed identities and local converse identify outputs on overlapping marked loci; \eqref{calc:249b} and the inverse at the shared marked test give inverse uniqueness. Moving scalar twists between the inputs completes \eqref{calc:301l}.
\end{proof}

\subsection{The absolute sign and primitive descent}

\begin{proposition}[The absolute sign at an induced minimum]\label{calcs:E3.64}
For an induced minimizing test \(T=\Ind_{P/F}\chi\), the signed comparison and inverse hold on full scalar orbits throughout
\begin{equation}\label{calc:301m}
\fitmath{.86\linewidth}{0<u<m-i.}
\end{equation}
\end{proposition}
\begin{proof}
We first verify the two identities used in the proof of
Proposition~\ref{calcs:E3.62}. We take an arbitrary reference
label in \eqref{calc:301k}.
As \(L_0\ge i\) and \(u<L_0+i\), we have \(u<2L_0\).
Write \(d_0=L_0-u/2>0\) and set
\begin{equation*}
\fitmath{.987\linewidth}{M=M_g/H,\qquad y=x/H,\qquad v=t/H,\qquad
 e_z=\det(I+M+zI)/\det(I+M),\qquad
 \mathcal L(c)=\psi_P^\circ(Hc).}
\end{equation*}
The filtered order of \(M\) is \(d_0\); \(y,v\) have order at least \(d_0+1/2\). We have
\begin{equation}\label{calc:301n}
\fitmath{.86\linewidth}{i+2d_0>L_0,\qquad v_P(2)+2d_0>L_0,\qquad
              \mathcal L(\delta c)=\mathcal L(c)}
\end{equation}
for every \(c\in P\). The last identity is exact: \(c-\delta c\) is a ground scalar and \(sH=B-B^\sigma\) has trace zero. Errors of scalar order greater than \(L_0\) will now be discarded only inside \(\mathcal L\).

First, for every unit \(e=1+b\) with \(v_Pb\ge d_0\),
\(\eta(e)=\mathcal L(\delta e/e).\)
Indeed \(e/e^\sigma-1\) has order \(\ge d_0+i>(m-i)/2\), so application of \(\chi\) uses the raw midpoint \(B\). Since \(e-e^\sigma=\delta e/s\), the exact exponent in \(\mathcal L\) is \(\delta e/e^\sigma\). Changing the denominator to \(e\) costs order at least \(2d_0+i>L_0\). In particular this applies to \(e_v=N(1+t/(H+g))\).

In the exponent of \(\Delta_\beta(A(x))/\mathcal D(M_Z)\) from \eqref{calc:301k}, factor \(H\) out of each high and low matrix and use \(\mathcal L\) in place of \(\psi_P^\circ\). Put
\(W=M+yI,\qquad U_0=I+M,\qquad U=U_0+yI,\qquad L_A=A^{-1}\delta A.\)
The dimensionless exponent is congruent modulo orders \(>L_0\) to
\begin{equation*}
\fitmath{.987\linewidth}{\tr\{(y^2I-M^2)L_W+M^2 L_M
                         +(y^2I-M^2)L_U+M^2 L_{U_0}\}.}
\end{equation*}
Indeed factoring \(H\) out of a logarithmic matrix adds \((\delta H/H)I\) with an error of relative order at least \(i\) by the product bound for \(\delta\). Each multiplying coefficient has order at least \(2d_0\). The total added scalar trace is \(4y^2\delta H/H\), invisible by \eqref{calc:301n}. The determinant log-derivative approximation in the low terms and the error in \(Z\) are valid by the same precision and \eqref{calc:301i}.

Modulo terms of order greater than \(L_0\), the displayed
matrix expression equals \(\tr(L_U-L_{U_0})-2\delta y\).
For the low terms use \((y^2I-M^2)=(yI-M)W\). For the high terms first use the same factorization with \(U_0\) in place of \(M\), and then add \(\tr((U_0^2-M^2)(L_U-L_{U_0}))\). The two factorizations contribute exactly \(2y\tr\delta M+4y\delta y-2(\tr M)\delta y-2\delta y\). The first three terms have order greater than \(L_0\) by \eqref{calc:301n}. Since \(U_0^2-M^2=I+2M\) and \(L_U-L_{U_0}\) has order at least \(v_P y\), its \(2M\)-term is invisible as well. None of these steps discards a doubled linear term.

Now \(U,U_0\) themselves are the identity plus matrices of order at least \(d_0\). Thus their determinant log derivatives equal \(\tr L_U,\tr L_{U_0}\) individually modulo order \(i+2d_0>L_0\): in the two-by-two determinant only the quadratic term in the increment has a Leibniz error. Products and inverses of scalar units congruent to one in grade at least \(d_0\) have the logarithmic addition rule to this same precision, by subtracting their constant terms before applying the product bound. Hence the trace difference is \(\delta e_y/e_y\).

By \eqref{calc:301k} and the exact evaluation of \(\eta\), the phase still to be checked is therefore
\begin{equation*}
\fitmath{.987\linewidth}{\mathcal L\!\left(\delta e_y/e_y-\delta e_v/e_v
                                  -2\delta y+2v\right).}
\end{equation*}
Here \(v-y\) has grade at least \(v_P y+i\) by \eqref{calc:301i}. If \(P_0=\tr M, N_0=\det M\), then
\begin{equation*}
\fitmath{.987\linewidth}{e_z=1+\frac{(2+P_0)z+z^2}{1+P_0+N_0}.}
\end{equation*}
Consequently \(e_y/e_v\equiv1+2(y-v)\) modulo orders \(>L_0\), because every other term of the difference contains \(y-v\) times a quantity of order at least \(d_0\). The same bound permits removal of the denominator in its logarithmic derivative. The above phase is \(\mathcal L(2\delta(y-v)-2\delta y+2v)=1\) by \eqref{calc:301n}. This proves \(f_R=(\Theta\mathcal D)(M_Z)\) throughout the range. This is the first identity.

For the second identity take the extension
\(\xi_N\circ j=\xi/\mathcal D\) and evaluate the quotient
at the mark directly. Write \(U_0=I+M\) as above. Since
\(g_*=g(1+g/H)\), its two logarithmic terms give
\[
 \mathcal D(M_{g_*})=
 \mathcal L\!\left(\tr\big((2M-I)\delta M+L_{U_0}-M^2\big)\right).
\]
Indeed \(L_{G_0}=L_M+(\delta H/H)I\) up to order at least
\(i\), and \(\delta H/H=-B/B^\sigma\) agrees with \(-1\)
to that precision. The prefactor \(M^2\) makes the error
invisible by \eqref{calc:301n}. Now use
\(M^2 U_0^{-1}=M-I+U_0^{-1}\). The term \(2M\delta M\)
is negligible, and the determinant calculation above gives
\[
 \mathcal D(M_{g_*})=
 \mathcal L(-\tr M-\tr M^2)\,\eta(\det U_0).
\]
The character is quadratic, so this is also its inverse.
Since \(2p-p_*=H\tr(M-M^2)\), the entire quotient is
\(\mathcal L(-2\tr M^2)=1\) by \eqref{calc:301n}.
These two calculations complete the proof of
Proposition~\ref{calcs:E3.62}. Proposition~\ref{calcs:E3.63}
now extends the comparison to all tests in \eqref{calc:301m}.
\end{proof}

\begin{proposition}[Primitive descent in the intermediate interval]\label{calcs:E3.65}
The induced comparison of \eqref{calc:301m} uses the interpolation range of \eqref{calc:300e} with its ordinary labels, independently of primitive descent. For a primitive minimizing test with projective break \(i=m/3\), the signed correspondence and its inverse descend through the tame cubic throughout \(m/2<u<2m/3\), completing \eqref{calc:300f}.
\end{proposition}
\begin{proof}
The induced proof of \eqref{calc:301m} is independent of
\eqref{calc:300f}. For clarity, in \eqref{calc:301l} the bound
\(2b+1<m-i\) implies \(b\le(m-1)/2\) as required in \eqref{calc:300e}.
The argument \(c+g_*\) in \eqref{calc:300c} has even valuation \(-2d\).
Thus for \(u\le L_0\) the rule of Lemma~\ref{calcs:E3.61} applies also
after odd tame lifting with trace and norm \(\ell p_*,\ell n_*\).
The reflected centre has order \(d-u\ge-r\). This uses the high-input
formula, the low-character response and the integral Proposition~\ref{calcs:E2.9}, without
the primitive split comparison.

\proofstep{1}{Descent at primitive minimizing marks}\hypertarget{proofstep:5856716}{} 
We now descend \eqref{calc:301m} for $m/2<u<2m/3$.
Put \(i=m/3\), which need not be integral. We use
\eqref{calc:259c} only for the multiplicity space, taking the
standard twists from \eqref{calc:291c}. We then apply
\eqref{calc:267a}, \eqref{calc:269b} and
Proposition~\ref{calcs:E2.9}, followed by
\eqref{calc:291b}--\eqref{calc:295d}, \eqref{calc:297c},
\eqref{calc:298b} and \eqref{calc:300e}. This puts us in the
setting of the induced comparison \eqref{calc:301m}.
For the cubic \(J/F\) of \(T\), use primes for scaled indices. Then \(m'=3i',\ L'_0=i'\), and \(i'<u'<2i'=m'-i'\). Over \(J\) the multiplicity construction agrees with the induced family: writing \(T_J=\Ind_{P/J}\chi\), the relative arithmetic input is \(R_J|_{W_P}\) by the projection formula. It is irreducible of Swan \(u'\) since \(u'/2<i'\) and the quotient below that break is unchanged over \(P\). Thus \eqref{calc:301m} gives a full match there.

At the ground mark, choose the reference \(\rho_0\) in \eqref{calc:295a}. Its actual restriction is an admissible reference upstairs by \eqref{calc:297c} and the determinant transport. The existence over \(J\) implies \eqref{calc:295b} there, by necessity. The centre operation of \eqref{calc:295c} is respected by embedding as in \eqref{calc:298b}. Hence the multiplicativity defect downstairs has cube one by \eqref{calc:298b}. Choose representatives trivial on a uniformizer and residue units, since alterations by such characters do not affect the normalized defect. The low variations are two-primary by \cite[4.2]{DeligneHenniart} against the positive slopes \(\ge u/2>r\), so the defect is one. The two extension signs are distinguished as in \eqref{calc:295d} by comparing the dual pair at \(1,D^{-1}\). This constructs the ground match on all minimizing tests and the standard factors, uniquely in both directions by Proposition~\ref{calcs:E3.35} and the finite counts.

For precision, here is why the same single cubic suffices for the remaining tests. We use \eqref{calc:292a} for different depths and \(d>u\). If \(r<d\le u\), every slope of \(W=T(T')^\vee\) exceeds \(u/2\). Otherwise there is a nonzero intertwiner on \(H=W_F^{u/2+}\). Since \(T|_H\) is irreducible, this intertwiner is an isomorphism and the intertwiner space is a line. Thus \(T'=T\alpha\) for a scalar \(\alpha\) trivial on \(H\). Its height is at most \(r\), so \eqref{calc:291b} gives \(d\le r\), a contradiction. Divide the comparison by the square of the quadratic pair factor. The arithmetic ratio is the constant for \(W(R-2)\). On the compact side use \eqref{calc:267a}, \eqref{calc:268b} if \(d<a\), and \eqref{calc:270b}, \eqref{calc:270e} if \(d\ge a\), with their actual midpoint \(C\) of height \(d\). The scalar character \(\theta\) there has height \(d>u/2\). By induction and \cite[4.9]{DeligneHenniart} the two normalized ratios for actual restrictions cube, since the two rank-zero perturbations are the tame permutation difference and the low input minus two. The common coefficient and embedded midpoint over \(J\) are valid by the uniform tame lifting lemma and \eqref{calc:300e}. In the common group the norm of the quotient label follows directly from that lemma. In the other case use the full norm pullback as the extension in \eqref{calc:270b}.

It is enough to compare the true restriction of the ground relative input with the relative input matched by \eqref{calc:301m}. They have the same determinant and can be presented at the same \(G\) by \eqref{calc:297c}, \eqref{calc:298b}. Their normalized minimizing responses agree at all embedded ground centres by \eqref{calc:298b}. The ratio of labels needed in the high formula is read on \(1+G/C\), which modulo scalars equals
\begin{equation*}
\fitmath{.987\linewidth}{1+\frac{Z}{G},\qquad Z=-\frac{N(G)}{C+\Tr G}.}
\end{equation*}
This proves equality of the cubes. To remove the power,
twist $R$ so that its determinant is two-primary. Indeed the
unramified part has a square root, and squaring is invertible
on the odd-order residue characters. On these twists \eqref{calc:291b}
is norm pullback. The minimizing match is unique, so moving
the twist to the other test preserves the match and its
positive excess $d$. Both normalized roots are now two-primary
by \cite[4.2]{DeligneHenniart}. The common squared quadratic
prefactor agrees by the squared theorem used in
\eqref{calc:292a}. Hence the signed roots agree.
Only the values on embedded centres entered the descent.

In particular, if \(i\le d<(m+1)/2\), then
\[
 \gamma_F(Y\otimes(T')^\vee)=\gamma_F(\Pi\times(\tau')^\vee),
\]
since the pair conductors agree and the Euler factors are
trivial by \eqref{calc:249b}. The fixed-locus inverse is
independent of the chosen minimizing test. Indeed local
converse identifies the two compact outputs, and in the reverse
direction \eqref{calc:249b} puts the preimages on the same locus, where
\eqref{calc:295a} gives uniqueness. Moving scalar
twists between inputs as in \eqref{calc:275b}
completes \eqref{calc:300f}. For $2u<m$ use \eqref{calc:290a}.

At \(u=m-i\) the strict inequality \(i+2d_0>L_0\) in \eqref{calc:301n} becomes equality, and the scalar standard stability used in \eqref{calc:301b} can also reach its endpoint. If the test is induced this equality requires even \(i\) because \(m,u\) are odd. For \(u>m-i\), the arithmetic possibilities still divide at \(2L_0\) as in \eqref{calc:253b}, \eqref{calc:253c}; the two extensions in \eqref{calc:253c} cannot be distinguished by tests induced from that same field.
\end{proof}

\section{Inducing endpoints and interpolation of the full label}\label{sec:end-E3}\runningguide{Part \thepart\quad\S\thesection\qquad Inducing endpoints and interpolation of the full label}

At the inducing endpoint we first compute the standard factors
and the minimizing locus. Varying the determinant then gives the
individual characters needed for interpolation at equal depth.

\subsection{Standard factors and the minimizing locus}

\begin{proposition}[Standard factors at the inducing endpoint]\label{calcs:E3.66}
At \(u=m-i\) for an induced test, parity forces \(i\) even. Since \(m\) is odd and \(3i\le m\), one has \(L_0>i\) and \(u<2L_0\). Thus \eqref{calc:253b}, \eqref{calc:269b}, \eqref{calc:301a}, \eqref{calc:301d}, \eqref{calc:301e} all apply. Retain \(s=B/(B-B^\sigma)\), \(g,p,n,D\) of \eqref{calc:301d} with \(\psi_P^\circ\). Let \(\varepsilon_n=\psi_P^\circ(-sn/B)\), a sign since its argument is a unit in a dyadic field. Write \(\kappa_n\) for the unramified character of \(E^\times\) taking the value \(\varepsilon_n\) on a uniformizer. The determinant and every signed standard twist match exactly when
\begin{equation}\label{calc:304a}
\fitmath{.86\linewidth}{\omega_\rho=B_T(D)\,\kappa_n .}
\end{equation}
The sign is determined by the leading norm digit. In particular the standard conditions and the shallow minimizing norm-class condition together give nonempty fibers of the same size for every input in both directions.
\end{proposition}
\begin{proof}
Here is the endpoint variation over \(P\). For a character \(\vartheta\) of height exactly \(u\) with normalized midpoint \(A\), the upper quadratic formula gives
\begin{equation*}
\fitmath{.987\linewidth}{\frac{w(R\vartheta)}{w(\vartheta)w(D\vartheta)}
                         =\psi_P^\circ(-n/A).}
\end{equation*}
Indeed \(g/A\) has quadratic field order \(u\), so the field-label contribution at \(1+g/A\) is ordinary. Its trace exponent \((p^2-2n)/A\) has positive order since \(v_Pp\ge-r\). Both \(p/A\) and \(n/A^2\) are in the true ordinary range of \(\vartheta\). Their phases cancel the numerator's \(p\) term and leave the displayed norm phase. The ordinary ratio for \(D\vartheta\) is evaluation at \(A\) since \(2r=u-1\). Determinants cancel the change to the raw additive character.

For a ground scalar \(\mu\) of height \(h<m/2\), \(\chi\mu_P\) has height \(m-i=u\), and its normalized midpoint has the same leading digit as \(B/s\), since the pullback twist has strictly lower height. For \(h>m/2\) its height is strictly greater than \(u\) and standard stability gives quotient one. Equality \(h=m/2\) is impossible by parity. Induction in virtual dimension zero expresses the ground standard epsilon as the quadratic product for \(T\mu,T_D\mu\) multiplied by \(\varepsilon_n\) in the lower case and one in the upper case. By \eqref{calc:301a}, \eqref{calc:258a} the product corresponds to determinant label \(B_T(D)\). The argument \(\gamma+C\) has odd valuation \(-m\) in the lower case and even valuation \(-2h\) in the upper case, so \(\kappa_n\) supplies exactly the required multiplier. Its restriction to \(F^\times\) is one. Determinant and standard-twist determination as in \eqref{calc:269b} gives necessity. Formula \eqref{calc:301d} already matches norm classes by a shell bijection independently of the determinant condition; unramified correction does not change the prescribed trace class or the normalized shallow variation. More explicitly the map \(n\mapsto n_E\) in \eqref{calc:301d} has leading digit equal to a fixed unit times the leading digit of \(n\) under the shallow isomorphism. This multiplier only involves \(B,s,A,\gamma\), since \(p/A,n/A^2\) have positive order. Thus a given compact norm digit recovers \(\varepsilon_n\) before recovering \(D\) from \eqref{calc:301a}, after which \eqref{calc:301d} recovers the norm class at every grade. Equation \eqref{calc:293a} supplies the two equal label-fiber sizes.

The full character law \eqref{calc:301f}, \eqref{calc:301g} for the test itself extends to this endpoint: its standard-variation proof uses \(M\ge m-i=u>2r\), and the phase estimates require only \(i+L_0-2r=1>0\) and \(m-i-2r=1>0\). The compact trace \(\ell p_*\) remains allowable: \(2n/H\) is integral and hence negligible in the trace class modulo \(\pp_E^{-c}\); it need not be discarded in an absolute phase. The remaining endpoint minimizing calculation must retain all residue terms at equality in \eqref{calc:301n}, including the scalar correction \eqref{calc:304a}.
\end{proof}

\begin{proposition}[The minimizing locus at the inducing endpoint]\label{calcs:E3.67}
At the endpoint of \eqref{calc:304a}, the corrected determinant admits a unique relative class matching the standard factors and every signed minimizing test, in both directions on the fixed minimizing locus:
\begin{equation}\label{calc:304b}
\fitmath{.86\linewidth}{u=m-i.}
\end{equation}
\end{proposition}
\begin{proof}
Here \(i\) is even, \(L_0>i\) and \(d_0=L_0-u/2=(L_0-i)/2\) is a positive half-integer. In fact \(v_P(2)=i\) and \(2s\in U_P^1\): \(D_B=B-B^\sigma\) has odd order \(-m+i\), whereas \(\Tr B\) has even order at least \(-m+i\), hence strictly greater. We use \(2B=D_B+\Tr B\).

First the test-label law \eqref{calc:301f}--\eqref{calc:301g}
still holds through height \(r\). Indeed, in its proof
\(M\ge u=2r+1\), so \(M-r>M/2\) and the rank-one
variation remains ordinary. At this grade the norm cross term
has order at least
\[
 M-r+i/2-h\ \ge\ (L_0+1)/2-r+i/2=1.
\]
The bound \(M-h\ge(L_0+1)/2>c\) still places the relative
midpoint correction in \(U_P^{c+1}\). The errors from conjugation
and from restoring the scalar part in the midpoint calculation
have the common lower bound \(i+L_0-2r=1\), and the affine
product precision still exceeds \(r\) since \(r<L_0,m/2\).
Thus \(B_T\) is multiplicative on these tests. Also
\(p_*=q(p)-2n/H\) differs from \(q(p)\) by an integral
element, which suffices modulo \(\pp_P^{-c}\).
This uses only the rank-two comparison in \eqref{calc:301a}.
We use \(G_0=M_g\) and \(M=G_0/H\) as in \eqref{calc:301n}. Define \(\mathcal D\) by \eqref{calc:298v} on principal units of \(K\). It is a quadratic character there. In its product calculation the two nonconstant increments have filtered orders at least \(1/2\), so the Leibniz correction against \(G_0^2/H\) is positive even though \(\nu(G_0^2/H)=-i\). Doubling an exponent gains at least \(1/2\) beyond order zero. On scalar principal units it equals \(\Delta_D\), since the extra coefficient \(2n/H\) is integral and the logarithmic derivative has positive order. Thus the discrepancy between the corrected compact and arithmetic labels, multiplied by \(\mathcal D\), kills scalar principal units.

The centre and field-argument identities \eqref{calc:301h}, \eqref{calc:301i} remain valid. In \eqref{calc:301h} the conjugated high norm errors cost at least \(L_0-r+i=r+1\) and \(2L_0-u+i=L_0>r\). In \eqref{calc:301i} the scalar error \(z(t-z)/H\) has order at least \(L_0-2r+i=1\); the other relative error has order at least \(r+1\). This is also sufficient in \eqref{calc:301k}, since \(v_P(2)+L_0-2r=1\). A ground scalar in the label prefactor cancels upon normalizing at the marked test; the extra unramified determinant in \eqref{calc:304a} does not change the true compact centres. As before \(G\) may have exact trace \(\ell p_*\) and norm \(\ell n_*\), using the trace class observation in \eqref{calc:304a}. In particular \eqref{calc:301k} still gives the normalized discrepancy, and \(Z\) is a principal unit.

Here are the endpoint precision changes in the proof of \eqref{calc:301n}. The inputs \(y,v\), diagonal increments, and scalar cone of order \(\ge d_0\) all have order at least \(d_0+1/2\). In particular \(\eta(e)=\mathcal L(\delta e/e)\) for the scalar units in that proof, by the same argument using \(i+2(d_0+1/2)>L_0\) and \(i+d_0+1/2>u/2\). We use the logarithmic rule for \(\mathcal D\) only at the principal-unit ratios \((G_0+x)/G_0\) and \((G_0+H+x)/(G_0+H)\). In a product \(BJ\) with \(J-I\) of order \(\ge1/2\) the normalized Leibniz error has order \(\ge i+1/2\); cyclicity against \(G_0^2\) permits use of the difference of the two logarithmic matrices. This also permits factoring \(H\) from numerator and denominator of each ratio before taking that difference, since it gives the identical principal-unit ratio. The remaining terms with \(y^2\) have order at least \(2d_0+1\) before any error. Thus the dimensionless four-term trace in the proof of \eqref{calc:301n} still applies, although individual unnormalized field arguments would lack precision.

In its reduction to \(\tr(L_U-L_{U_0})-2\delta y\), each doubled quadratic term contains \(y\) or \(\delta y\), or the factor \(L_U-L_{U_0}\) of order \(\ge v_Py\). Their orders are strictly greater than \(L_0\) since \(i+2d_0=L_0\). In comparing the two determinant log derivatives, there is one possible error exactly in grade \(L_0\): the Leibniz defect of the product of the two off-diagonal entries of \(M\). These entries are identical in \(U\) and \(U_0\). Diagonal increments have integral order \(\ge d_0+1/2\), so their defects have strictly higher grade. The common off-diagonal defect has equal residue after division by either determinant, because both determinants are principal units. It cancels in the difference. Scalar products and inverses involving the determinant increments still gain the extra half-grade. Finally \(v_P(v-y)\ge i+d_0+1/2\), so multiplying this difference by a quantity of order at least \(d_0\) costs \(>L_0\). The last two logarithmic derivatives cancel with the linear additive term exactly as in \eqref{calc:301n}, using \(\mathcal L(\delta c)=\mathcal L(c)\). This proves normalized multiplicativity also at equality. After adjustment the character \(\Xi=(\xi_N\circ j)/\xi\) equals \(\mathcal D^{-1}\) on \(U_K^1\); on \(P^\times\) it is \(\Delta_D\kappa_n\), with \(\kappa_n\) transported by valuation.

For the absolute mark the arithmetic/compact quotient is
\begin{equation*}
\fitmath{.987\linewidth}{\varepsilon_n\,\psi_P^\circ(2p-p_*)\,
           \eta(1+p/H+n/H^2)^{-1}\,\Xi(g_*).}
\end{equation*}
This follows from the two Mackey factors as in \eqref{calc:301j}, now using \(B_T(D)(\gamma)\kappa_n(\gamma)=D(B)\varepsilon_n\). Put \(b=p/H+n/H^2\). Its order is at least \(d_0+1/2\). Squaring the first two phase factors, including \(\eta\), uses
\begin{equation*}
\fitmath{.987\linewidth}{\eta(1+b)^2=\mathcal L(2\delta b)=\psi_P^\circ(2p+2n/H),
       \qquad \psi_P^\circ(2p_*)=\psi_P^\circ(2p).}
\end{equation*}
The denominator error in the first identity is strictly above grade \(L_0\); in the second, \(2p^2/H,4n/H\) have positive order. The remaining sign from these phases is \(\psi_P^\circ(-2n/H)=\varepsilon_n\) since \(2s\in U_P^1\) and \(sn/B\) is a unit.

Compute \(\Xi(g_*)^2\) without assigning \(\mathcal D\) a value on odd valuations. Since \(g_*/g\in U_K^1\), this is \(\Xi(g)^2\). Write \(L=G_0^2/(-n)=I-(p/n)G_0\), a principal-unit multiplier. Then \(G_0^2 L^{-1}=-nI\) exactly, so
\begin{equation*}
\fitmath{.987\linewidth}{\mathcal D(L)=\psi_P^\circ\big((n/H)\delta(p^2/n)\big)
              =\psi_P^\circ\big((p^2/H)\delta n/n\big)
              =\Delta_D(-n).}
\end{equation*}
Indeed \(v_P(p^2/n)\ge1\), so its relative Leibniz errors of grade \(i\) disappear against \(n/H\) of order \(-i\). The term \(2p\delta p/H\) has positive order and the last character is quadratic. As \(g^2=(-n)L\), this gives \(\Xi(g_*)^2=\kappa_n(-n)=\varepsilon_n\). The squared marked quotient is therefore one. The two extensions differ by the same unramified quadratic
character as in the proof of \eqref{calc:301j}. It negates
all minimizing values together, so exactly one extension
matches them all. This choice does not alter the correction
\(\kappa_n\) on \(E^\times\). The inverse follows by \eqref{calc:301e} and the bijection of equal-size norm and determinant fibers in \eqref{calc:304a}.

The nonminimizing interpolation of \eqref{calc:301l} has a genuine endpoint obstruction here: it needs \(b>u/2\) and an ordinary arbitrary-label variation proved for \(2b<m-i\). At equality these conditions are incompatible over every tame scaling. The remaining high-test phase must recover the first variation beyond this height or avoid that interpolation.
\end{proof}

\begin{proposition}[Different-depth tests at the endpoint]\label{calcs:E3.68}
At \(u=m-i\), use the match of \eqref{calc:304a}
and \eqref{calc:304b}. For \(d\ge m\) we have
\begin{equation}\label{calc:304c}
\fitmath{.86\linewidth}{\gamma_F(Y\otimes(T')^\vee)=\gamma_F(\Pi\times(\tau')^\vee).}
\end{equation}
This covers every different-depth test and the equal-depth
case \(d=m\). At different depths \(d=4\max(m/2,\operatorname{depth}T')-m\), so this includes depth-zero and scalar-dominant tests.
\end{proposition}
\begin{proof}
Indeed let \(Z=\chi (T'|_{W_P})^\vee\). If the test depth is greater than \(m/2\), its two slopes on this high input exceed \(u\) by the quadratic Herbrand function. If the test depth is smaller, \(Z\) has both slopes \(u\). At equal depth \(d=m>L_0\) the same conclusion follows from \eqref{calc:271a}, since \((m+L_0)/2=u\). In both cases of slope exactly \(u\), the determinant of \(Z\) has height strictly below \(u\). In fact \(\det Z=\chi^2((\det T')_P)^{-1}\); the leading character of \(\chi\) at height \(u\) has exponent two, and \(\det T'\) has ground height at most \((m-1)/2\). Its pullback to \(P\) has height at most \(\max(i,m-1-i)=u-1\). Therefore the reciprocal trace \(C_Z=\tr(X^{-1})\) of a full high coefficient has order \(>u\): its trace is ordinary for the determinant above the half-height and its norm has order \(-2u\), as in \eqref{calc:281b}. Now \eqref{calc:281c} for the odd input \(R\) of slope \(u/2\) gives \(w_P(Z(R-1-D))=\psi_P^\circ(n C_Z)=1\), since \(u>3u/4\). For slopes strictly above \(u\) the same conclusion is 4.6. Thus the arithmetic root is the product of the two quadratic pair roots for \(T,T_D\).

On the compact side \eqref{calc:275a} at different depths or \eqref{calc:270b}, \eqref{calc:270e} at \(d=m>u\) gives the product for \(\tau_0,\tau_{B_T(D)\kappa_n}\). The second factor is the unramified scalar twist by sign \(\varepsilon_n\) of the factor with \(\tau_{B_T(D)}\): the ground unramified sign pulls back to \(\kappa_n\) on this totally ramified quadratic field. Its effect is one because the quadratic pair Swan is even (\(4\max(m/2,\operatorname{depth}T')\) at different depths and \(2m\) at the equal-depth endpoint). The pair Swan of \(T_D,T'\) is that of \(T,T'\), since the change by \(D\) on \(P\) has strictly smaller height than the slopes of \(Z\).

After the unramified sign just checked, use \eqref{calc:301a} and the individual quadratic comparisons for \(T,T_D\) as in the shortened \eqref{calc:301c}. Together with \eqref{calc:249b} this proves \eqref{calc:304c}. The remaining nonminimizing equal-depth excesses at this endpoint are now \(r<d<m\).
\end{proof}

\subsection{Recovery of individual characters at the endpoint}

\begin{lemma}[The first defect of test multiplicativity]\label{calcs:E3.69}
At \(u=m-i\), after the odd tame scaling described below, let \(b=(u+1)/2\) and suppose \(u+2<\min(m,2L_0)\). For test labels \(\beta_1,\beta_2\) of heights at most \(b\), with normalized midpoint centres \(x,y\), the polar character of the map \(B_T\) is
\begin{equation}\label{calc:304d}
\fitmath{.86\linewidth}{\frac{B_T(\beta_1\beta_2)(\ell w)}
 {B_T(\beta_1)(\ell w)B_T(\beta_2)(\ell w)}
   =\psi_P^\circ\!\left(\frac{xy}{B-B^\sigma}
                              \frac{\delta w}{w}\right)\qquad(w\in P^\times).}
\end{equation}
\end{lemma}
\begin{proof}
At \(u=m-i\), pass if necessary to an odd totally tamely ramified cubic and use the scaled notation. We can arrange \(u+2<\min(m,2L_0)\) because \(i>0\) and \(L_0>i\). Thus \eqref{calc:301a} gives the label map \(B_T\) through height \(b=(u+1)/2=r+1\), by taking the auxiliary Swan \(2b+1=u+2\). This does not require \eqref{calc:301b} at the auxiliary Swan. For labels \(\beta_1,\beta_2\) of heights at most \(b\) take midpoint centres \(x,y\) on \(U_P^{\lfloor b/2\rfloor+1}\). The coefficient before the logarithmic derivative has order at least \(-1\). In particular a linear law at this test height cannot simply be assumed.

To prove the formula write \(w\) as a ground multiple of \(B+C\), with \(C\in F\); for a ground scalar the formula is one by central restriction. At a ground twist \(\mu\) with midpoint \(C\) as in \eqref{calc:301f}, set \(\vartheta=\chi\mu_P\), \(M=\max(m,2\Sw\mu)-i\ge u=2b-1\), and take a true normalized midpoint \(A\) for \(\vartheta\). The reciprocal of the compact label value at \(\gamma+C\) is the true raw standard variation of \(\vartheta\). At the normalized additive character the single variation at \(x\) is
\begin{equation*}
\fitmath{.987\linewidth}{\frac{w(\vartheta\beta_1)}{w(\vartheta)}
      =\psi_P^\circ(x)\,\vartheta(1+x/A)^{-1}\beta_1(A+x)^{-1}.}
\end{equation*}
Indeed compute the Tate integrals with midpoints \(A,A+x\). If \(M\) is odd the remaining ordinary quotient is a point. If \(M\) is even, its middle unit sum is identical because \(\beta_1(1+z)=\psi_P^\circ(xz)\) on grade \(M/2\ge\lfloor b/2\rfloor+1\). The same applies to \(y,x+y\); the raw scaling cancels in the second quotient.

Dividing the variation at \(x+y\) by the two single variations gives the \(\vartheta\)-value at \(1+xy/[A(A+x+y)]\), times the inverse \(\beta_1,\beta_2\) values at \(1+y/(A+x),1+x/(A+y)\). The first increment lies in the ordinary subgroup for \(\vartheta\), the other two in those of the low labels: \(b\ge3\) and \(M-b\ge b-1\). Their combined phase is \(\psi_P^\circ(-xy/A)\), since replacing each denominator by \(A\) in the three linear exponents incurs order at least \(2M-3b\ge b-2>0\). Reciprocal compact evaluation reverses this sign.

For \(M\ge 2b+1\) both claimed exponents are trivial. At \(M=2b-1,2b\), the grade \(M-r\) in the proof of \eqref{calc:301f} is the true midpoint; here \(A=(B+C+a_0)/s\) and \(a_0/(B+C)\) has order at least \(c+1\ge2\), with \(c=\lfloor u/4\rfloor\). Therefore \(xy/A\equiv sxy/(B+C)\) modulo positive order even in the worst grade \(-1\). Since \(s/B=1/(B-B^\sigma)\), this is precisely \eqref{calc:304d} for \(w=B+C\). Ground scalars cancel in all three labels. This identifies the polar character at exactly the height needed for a replacement of \eqref{calc:300b}. The absolute label and determinant interpolation are treated in Lemma~\ref{calcs:E3.70}--\ref{calcs:E3.72}.
\end{proof}

\begin{lemma}[Individual labels beyond the midpoint]\label{calcs:E3.70}
In the scaled endpoint setup of \eqref{calc:304d}, an actual test label \(\alpha=B_T(\beta)\) of height at most \(b=(u+1)/2\) has the full field-value formula \eqref{calc:304e}, including its ordinary-character remainder. Its normalized midpoint is \(\ell(z+z^2/H)\) on \(U_E^{\lfloor b/2\rfloor+1}\). Both assertions hold over unramified extensions with the true lifted labels and trace additive characters.
\end{lemma}
\begin{proof}
In the endpoint setting of \eqref{calc:304d}, increase the odd tame ramification index as needed, retaining the scaled notation. Write \(b=(u+1)/2\), \(r=b-1\), \(k_b=\lfloor b/2\rfloor+1\), \(a=(m+1)/2\). Let \(B\) be the true raw midpoint of \(\chi\) and put \(\psi_{\rm raw}=\psi_F\circ\Tr_{P/F}\). For \(w=A_w+B_wB\ne0\) define \(L_w=sB_w/w\), and set \(U_\chi(t)=\chi(1+t)\psi_{\rm raw}(-Bt)\) for \(v_Pt\ge r\). If \(\beta\) has height at most \(b\) and normalized midpoint \(z\) on grade \(k_b\) of order at least \(-b\), its label \(\alpha=B_T(\beta)\) satisfies
\begin{equation}\label{calc:304e}
\fitmath{.86\linewidth}{\frac{\alpha(\ell w)}{\beta(w)}
 =\psi_F\!\left(N(sz)\frac{A_w B_w}{Nw}\right)
   \psi_P^\circ(L_w z^2)\,U_\chi(L_w z).}
\end{equation}
In particular the true normalized midpoint of \(\alpha\) on grade \(k_b\) can still be taken to be \(\ell(z+z^2/H)\). The formula determines both absolute test values in \eqref{calc:300b}, including the one at \(B\).

To prove this, scalars follow from \eqref{calc:301a}. Otherwise put \(C=A_w/B_w\), \(h=\max(0,-v_FC)\) (take \(h=0\) at zero), \(M=\max(m,2h)-i\) and \(A'=(B+C)/s\). We use the ground twist \(\mu\) at \(C\) of \eqref{calc:301f}. For \(\vartheta=\chi\mu_P\) take a true midpoint \(A=A'(1+j)\) with \(v_Pj\ge M-h\). Indeed on grade \(k_M=\lfloor M/2\rfloor+1\) the raw linear exponent is \((B+C)t\) plus the phase \(\psi_F(CNt)\). Both \(\Tr t,Nt\) lie in the ordinary range for \(\mu\), by \(v_F\Tr t\ge\lfloor(v_Pt+i+1)/2\rfloor\) and \(v_FNt=v_Pt\). The norm phase is additive there, as the quotient by the linear phase of an ordinary character, and vanishes on grade \(h+1\) within this ideal. If already trivial, take \(j=0\); otherwise additive duality gives its normalized linear coefficient of order at least \(-h\). Dividing it by \(A'\) proves the bound. Uniformly \(M-h\ge a-i=(L_0+1)/2>\max(b/2,i/2)\).

Put \(k=z/A\) and \(k'=z/A'=L_wz\). Both have order at least \(M-b\ge r\). We may assume \(r\ge k_b\) and \(i\ge 6\) by tame scaling. At this grade \(M-b\), the ordinary norm formula for \(\mu\) still holds: when \(h<a\) use \(M-b=r\) and \(h\le a-1\); when \(h\ge a\) use \(M-b=2h-i-b\), which increases by two per increase of \(h\). At the two threshold heights the above trace and norm bounds are strictly above \(h/2\) since \(m>3i\). Inverting the single variation in \eqref{calc:304d}, including the raw scaling \(\beta(s)\), gives the discrepancy at \(B+C\) as
\begin{equation*}
\fitmath{.987\linewidth}{\beta(1+j)\beta(1+k)\,\vartheta(1+k)\psi_P^\circ(-z)
   =\psi_F(CNk)\,U_\chi(k)\,
      \psi_P^\circ\!\left(zk+\frac{zj^2}{1+j}\right).}
\end{equation*}
Here \(\beta\) is ordinary at both increments. The \(j^2\) term has positive order. Replacing \(k\) by \(k'\) in \(zk\) costs order at least \(-1+v_Pj>0\). For the norm, \(v_F(CNk')\ge-i/2\), whereas \(v_F(N(1+j)-1)>i/2\) by the same trace and norm bounds. For \(U_\chi\), the quotient of the two arguments \(1+k,1+k'\) has increment of order at least \(r+v_Pj\ge b\), where \(\chi\) is ordinary. The error from its denominator has normalized order at least \(-u+2r+v_Pj>0\). This proves \eqref{calc:304e}, since \(CNk'=N(sz)A_w B_w/Nw\).

For the midpoint, more generally on \(U_P^2\) the last two factors in \eqref{calc:304e} equal one: \(L_w=(\delta w/w)/(B-B^\sigma)\), of order at least \(u+2\), and \(U_\chi\) is trivial at grade \(b\). The exact coefficient of the first factor in \eqref{calc:298u} differs from \((z^2/H)\delta w/w\) by an element of order at least \(i+L_0-2b+2=1\). For \(w=1+t,\ v_Pt\ge k_b\), removing the denominator costs order at least \(L_0-2b+2k_b>0\). The ground component of \(t\) can also be restored: the trace of \(sz^2/H\) in \eqref{calc:301f} has quadratic order at least \(m-i-2b=-1\), hence at least zero because it is a ground scalar, and the ground component of \(t\) belongs to \(\pp_F\). Multiplicative precision of \(\ell\) exceeds \(b\) by the bounds at the end of \eqref{calc:301f}, since one may enlarge the odd tame index. The additive characters transport for order \(\ge-b\) there too: \((m-b)/2>\max(i,\lfloor m/4\rfloor)\) after scaling, using \(m>3i\). This proves the asserted midpoint. All calculations apply over unramified extensions with the lifted true labels and trace characters.
\end{proof}

\begin{proposition}[Full signed comparison at the endpoint]\label{calcs:E3.71}
At \(u=m-i\) the higher even-Swan row satisfies the full signed rank-two comparison and has its inverse on full scalar-twist orbits. Beyond \eqref{calc:304a}--\eqref{calc:304c}, it remains to
prove that for \(r<d<m\),
\begin{equation}\label{calc:304f}
\fitmath{.86\linewidth}{\gamma_F(Y\otimes (T')^\vee)=\gamma_F(\Pi\times(\tau')^\vee).}
\end{equation}
\end{proposition}
\begin{proof}
As in \eqref{calc:301l} use odd tame steps making \(T',R\) dihedral, and increase the odd ramification index so that in the scaled notation \(b=(u+1)/2<L_0\), \(2b+1<\min(m,2L_0)\), \(d-b\ge3\), with the precision of \eqref{calc:304e}. Such a choice exists since originally \(d,L_0>u/2\) and \(m>3i\). Keep \(Z,X,\Lambda,C,c=\ell^{-1}C,Q,D(z)=c+Q(z),P_X,R_0,e,\Phi\) of \eqref{calc:300b}, writing \(D\) without an argument for \(\det R\). The auxiliary algebra is étale since its double-root case has \(c=H/4\) of height \(L_0+2i=m>d\). The high and auxiliary slopes exceed \(b\), by the two slope formulas in \eqref{calc:301l}. In the distinct-group case the domain condition for \eqref{calc:300e} is \(d-b\ge a-v\), since \(a=(m+1)/2,\ v=m-d,\ b\le(m-1)/2\). Thus the polynomial character \(\Phi\) and its unramified norm compatibility in \eqref{calc:300b} are available.

Write \(V(z)=1+Q(z)/c\), \(w=Bc\). At every unramified extension, testing the quadratic pair at \(\Ind(\chi\beta)\) for \(z=ey\), \(y\) a unit, gives, before dropping either test evaluation in \eqref{calc:300b},
\begin{equation*}
\fitmath{.987\linewidth}{\Phi(1+yt)=\psi_P^\circ(2z-Q(z))\,\beta(R_0(z))\,
          \Delta_\beta(w)\,
          \psi_P^\circ\big((z^2/H)\delta V(z)/V(z)\big).}
\end{equation*}
Indeed the compact test at the two arguments \(\gamma,C+\ell Q(z)\) is the actual \(B_T(\beta)\) by \eqref{calc:301a}, \eqref{calc:304e}. Their transported product is \(B(c+Q(z))=w V(z)\) up to relative precision \(>b\). At this precision the discrepancy \(\Delta_\beta(v)=B_T(\beta)(\ell v)/\beta(v)\) is a character in \(v\). Also \(V(z)\in U_P^{d-b}\subset U_P^2\), where \eqref{calc:304e} gives the last phase. The signed quadratic calculation is the one in \eqref{calc:300b}, \eqref{calc:301l}, with true midpoint \(\ell Q(z)\). Both discrepancy factors depend only on \(z\). Varying the lower part of \(\beta\) proves \(R_0(ey)-1\in\pp_P^{k_b}\OO_P[[y]]\) by the same cleared-numerator argument as \eqref{calc:300b}.

We use \(G=M_g=\left(\begin{smallmatrix}0&-n\\1&p\end{smallmatrix}\right)\), \(S=G/e\), \(f=\det(I+tS)\). The filtered order of \(S\) is \(1/2\). The varying last phase interpolates to \(\mathcal D(V(G))\) by \eqref{calc:300a}: both nonconstant coefficients of \(V(ey)\) have order \(\ge d-b\). After multiplication by \(e^2/H\), the coefficients of \(\delta y\) have order \(\ge-i-1+d-b>-i\); the Leibniz errors have order \(\ge d-b-1>0\). The same estimates apply after substitution of \(S\), with cyclicity against the commuting factor \(G^2 V(G)^{-1}\) for the quadratic term. The ordinary \(\beta\)-phase gives \(\xi(R_0(G))\) as in \eqref{calc:300c}, since \(k_b>u/4\).

It remains to interpolate the fixed argument \(w=A_w+B_wB\) of \eqref{calc:304e}. Put \(L=sB_w/w\), \(c_w=(B^\sigma)^2 B_w/((B-B^\sigma)^2w^\sigma)\). The three scalar factors there are
\begin{equation*}
\fitmath{.987\linewidth}{\psi_P^\circ(c_w N z),\qquad
 \psi_P^\circ(L z^2-(B/s)Lz),\qquad
 \chi(1+Lz).}
\end{equation*}
The first identity is the exact trace calculation of \eqref{calc:298u}, prior to its approximation; \(v_Pc_w\ge L_0,\ v_PL\ge u\). The last character extends norm-compatibly by \(f\mapsto\chi(f(eL))\), since \(v_P(eL)\ge r>0\); divide it off before applying \eqref{calc:300a}. For the first, \(Nz=N(e)(y^2-y\delta y/s)\) exactly. The derivative coefficient has order \(\ge L_0-2b+i=-1>-i\). Its interpolated exponent is \(c_w\tr(G G^\sigma)=c_w(Np-n-n^\sigma)\), using entrywise conjugation and \(\delta=s(1-\sigma)\). Now \(v_P(n+n^\sigma)\ge-u+i\) by \(v_P2=i\) and quadratic ramification. This bound is odd, and the trace is a ground scalar, giving the strict improvement \(v_P(n+n^\sigma)\ge1-L_0\). Hence this factor is precisely \(\Delta_D(w)\) by \eqref{calc:301f} with the trace midpoint \(p\).

The quadratic term of the second exponent interpolates to \(L(p^2-2n)\) of positive order. Moreover \(f(eL)=1+Lp+L^2n\) has increment in grade \(b\), where \(\chi\) is ordinary. Its linear phase cancels the linear term of the second exponent, leaving
\begin{equation*}
\fitmath{.987\linewidth}{\psi_P^\circ\!\left((B/s)L^2n\right)
   =\psi_P^\circ\!\left((sn/B)(\delta w/w)^2\right)
   =\kappa_n(w).}
\end{equation*}
In fact \(\delta w/w\) has residue one for odd valuation and zero for even valuation, by the two opposite parities of the affine coordinates; the phase of the unit \(sn/B\) is the sign in \eqref{calc:304a}. This computes the full fixed-argument contribution, even when \(B_w=0\).

Consequently, writing \(p_*=\tr Q(G)\), the exact replacement for \eqref{calc:300c} is
\begin{equation*}
\fitmath{.987\linewidth}{\Phi(f)=\psi_P^\circ(2p-p_*)\,\xi(R_0(G))\,
           \mathcal D(V(G))\,\Delta_D(Bc)\kappa_n(Bc).}
\end{equation*}
To check its orientation, set \(\Xi=(\xi_N\circ j)/\xi\) as in \eqref{calc:304b}. The last two character factors together with \(\mathcal D(V(G))\) give \(\kappa_n(B)\Xi(c+Q(G))\), because \(\Delta_D(B)=1\), \(\Xi(c)=\Delta_D(c)\kappa_n(c)\), and \(\mathcal D\) is quadratic on principal units. The arithmetic normalized root is the expression in \eqref{calc:300c} with prefactor \(D(s)^{-2}\). The compact one has prefactor \([D(B)\kappa_n(B)]^{-1}\) and field label \(\xi\Xi\) at \(c+Q(G)\). Interchanging the two norms gives the compact \(\theta\)-evaluation exactly as in \eqref{calc:300c}. Using \(R_0(G)=H(c+Q(G))/P_X(G)\), \(\xi(H)=D(H)\), \(D(B)=D(s)^2D(H)\) proves equality on the chosen base.

For descent the extra sign obeys \(\varepsilon_{n,J}=\varepsilon_n^{[J:F]}\) at the ground coefficients and trace additive character. At every odd tame step the residue degree is odd, hence \(\kappa_{n,J}=\kappa_n\circ N_{EJ/E}\). Thus \eqref{calc:301l}'s true and matched compact lifts have the same corrected determinant. Their normalized minimizing values agree on the embedded ground centres by \eqref{calc:304b} and the high-slope induction there: the three slopes \(u/2,L_0,u/2\) are all greater than \(r\). The ratio at \(1+G_N/C\), where \(G_N\) is the compact coefficient, reduces modulo scalars to the ground centre \(-N(G_N)/(C+\Tr G_N)\) of order \(d-u\ge-r\). The two high normalized ratios therefore coincide upstairs for the true lifts. Both high inputs have smallest slope \(>u/2\), so the ground normalized ratios raise to the odd tower degree by 4.9 as in \eqref{calc:301l}; the new prefactor sign obeys the same rule. The tame and unramified scalar normalization and two-primary descent of \eqref{calc:301l} apply, and \eqref{calc:249b} gives the exponents and Euler factors. This proves \eqref{calc:304f}. By \eqref{calc:304a}--\eqref{calc:304c} every possible test now agrees. The marked inverse in \eqref{calc:304b}, the common minimizing locus from \eqref{calc:249b}, and local converse give the two inverse maps on full scalar-twist orbits as at the end of \eqref{calc:301l}.
\end{proof}

\subsection{Interpolation across the endpoint}

\begin{lemma}[Interpolation across the inducing endpoint]\label{calcs:E3.72}
Let the minimizing test be induced, with \(u\le m-i\), \(u<2L_0\), and \((u-1)/2<d<m\). Conditional on the prescribed marked coefficient and full label, the signed quadratic formulas, and the compact functional equations \eqref{calc:267a} and Proposition~\ref{calc:270}, determinant interpolation gives the signed equal-depth comparison of \eqref{calc:301l} and \eqref{calc:304f}. The interpolation requires no preliminary reduction making \(R\) and \(T'\) dihedral.
\end{lemma}
\begin{proof}
The comparison of quadratic pair factors in
\S\ref{sec:constituents} (Proposition~\ref{calc:303b} through
Proposition~\ref{calc:303e}) applies to the prescribed data.
Here \(m,u\) are odd and \(L_0=m-2i,\ r=(u-1)/2\).
We explain why the interpolation applies throughout
\(u\le m-i,\ u<2L_0,\ r<d<m\) without first making \(R,T'\)
dihedral. The first quotient in the proof of \eqref{calc:283a} uses only the unequal-depth formulas, before the assumption \(4r'<3s'\) on the low and high slopes \(r',s'\) is used for its later expansion. Apply that quotient to low \(R\) of slope \(u/2\). For a ramified high core and its scalar translates use Proposition~\ref{calcs:A2.8} and the two resultant formulas in the proof of Proposition~\ref{calcs:A2.6}. For an unramified induction use the upper scalar formula after the true unramified lift. For split \(Z\) multiply the scalar quotients, separately at the two possibly different heights. The low label then evaluates at \(P_X(g)\) and the high one at \(1+p/X+n/X^2\), with no unramified sign on a principal argument. Likewise the scalar variation of \(Z\) is the displayed formula following \eqref{calc:281c}, before any truncation using \(s'>3r'/2\). All these uses have strict slope separation. The compatible actual principal labels for \(X\) under unramified extension are supplied by the rank-two lift, including the split case. These are quadratic statements over \(P\).

After odd tame scaling take \(i\ge6,\ b=(u+1)/2\) with \(d-b\ge3,\ 2b+1<\min(m,2L_0)\), and \(2b+1<m-i\) if \(u<m-i\). Each strict inequality before scaling has positive slack and a sufficiently large odd ramification index works. We use \eqref{calc:301f} at the auxiliary Swan in the strict case and \eqref{calc:304e} at equality. In the strict case on \(w=Bc\) and \(V(z)=1+Q(z)/c\) together the whole discrepancy is the logarithmic phase of \eqref{calc:300b}, because \(\Delta_\beta(B)=1\). At equality use the fixed argument separately as below. The roots of the auxiliary polynomial have heights \(d,L_0\) if \(d<L_0\), otherwise both have height \((d+L_0)/2\), by the Newton polygon. A double root requires \(d=L_0+2v_P(2)\ge m\), outside this use. For generality the norm interchange requires only the determinant on the free quadratic algebra. The norm of \(f(e/a_0)\) belongs to \(U_P^{d-b}\) by the order of the trace \(e/c\) and the bounds on products of two increments, and the precision of \(\ell\) exceeds \(b\). Thus norms of these units commute with \(\theta_0\) including under further unramified extensions. For \eqref{calc:300e} the product in the two companion bases is valid because all conjugating field units centralize \(\gamma'\). The first discarded products after multiplication by \(\gamma'\) have filtered order \(2a_J-tm=1\), which puts their matrix traces in the maximal ideal. In particular no lower bound on \(2l_J\) by itself is needed.

To verify interpolation fix a truncation in the variable and a coefficient modulus. On coefficient grade \(j\ge1\) take ratios of the unit factors with parameters \(y+\varpi_P^j z,y\) in an unramified residue extension. Their norms have grade-\(j\) increments
\begin{equation*}
\fitmath{.987\linewidth}{\Tr\left(z\,t/(1+yt)\right).}
\end{equation*}
For a truncation at degree \(N\) take \(N\) distinct nonzero residues \(y\). The vectors of the first \(N\) coefficients form a Vandermonde basis over the extension, and \(z\) varies freely. Residue trace surjectivity gives the full ground space even if the degree is even. Induct on \(j\) through the coefficient modulus. This proves the exact determination in \eqref{calc:300a}. The coefficientwise derivative is additive and its Leibniz error for a product of integral series lies in grade \(i\). On a determinant monomial the sum of row weights equals the sum of column weights, so the error still lies there. Jacobi's determinant formula modulo that error gives the ordered trace \(\tr(S^{j-1}\delta S)\). With coefficients of order \(>-i\) this entails no loss in the character.

For \eqref{calc:300b}, varying the lower character on \(P^\times/U_P^{k_b}\) detects the valuation as well as the units of \(R_0(ey)\). The constant-normalized denominator is one modulo the maximal ideal. The cleared numerator of \(R_0-1\) has degree at most two, so three distinct residue units already suffice for its bound \(k_b\). The reciprocal denominator is a restricted series. At \(S=G/e\) the order \(b-u/2=1/2\) gives \(f-1\) strictly positive coefficient orders. The argument \(R_0(G)-1\) has base order at least \(k_b>u/4\), exactly sufficient for \(\xi\). In the variable discrepancy the derivative coefficients have order at least \(L_0+d-3b\), strictly greater than \(-i\) since
\(i+L_0+d-3b=(m-i-2b)+(d-b)>0 .\)
This holds also at equality \(u=m-i\). The same bound handles the Leibniz error after matrix substitution, and cyclicity makes the two quadratic contributions with \(\delta S\) equal inside the trace. Finally
\(N_0 f(e/a_0)=N_{K/P}(1+Q(g)/c)\)
by taking the two determinants in opposite order. The precision of \(\ell\) on the two nonconstant terms exceeds the required precision \(d\) after adding their orders \(\ge d-b\). This proves \eqref{calc:300c} in the strict case and the variable part of \eqref{calc:304f}.

At equality \(v_P(2)=i\) the fixed argument calculation in \eqref{calc:304f} uses the exact identity \(\delta=s(1-\sigma)\) on the entries, giving \(N(e)S(S-\delta S/s)=GG^\sigma\). The trace contribution of \(n+n^\sigma\) dies by the improvement from the odd grade \(-u+i=-L_0\) to an even grade, while \(v_P(Lp)\ge b,\ v_P(L^2 n)\ge u\). Thus the ordinary phase of \(\chi\) cancels the linear term at \(Lp\), leaving precisely the valuation sign \(\kappa_n(Bc)\). Keeping it both at \(B\) and at \(c\) gives the orientation of \eqref{calc:304f}. In the strict case \(u\le L_0\) the character \eqref{calc:298v} is trivial on principal units by the positive order of the logarithmic matrix there and on scalars by \(v_P(p^2/H)>0,\ v_P(2n/H)>0\). Consequently the direct even-valuation rule after \eqref{calc:301i} gives exactly the required label also at \(u=L_0\).

For descent the reflected argument has grade \(d-u\ge-r\) because \(d\ge r+1\). Thus only equality of the lifted minimizing responses on the embedded centres is used. The odd tame power law here is that of \eqref{calc:301l} applied to actual restrictions first, with the principal-unit lift \eqref{calc:300e}, before replacing the low compact representation. The minimum of the two high slopes is strictly greater than \(u/2\) since \(d,L_0>u/2\). This verifies the slope condition in that use of 4.9. The signed quadratic theorem supplies the squared reference directly. For \(d=m\) use \eqref{calc:301c} or \eqref{calc:304c}.
\end{proof}

\begin{proposition}[Standard factors above the inducing endpoint]\label{calcs:E3.73}
Let \(T=\Ind_{P/F}\chi\), \(h_0=m-i\), \(L_0=m-2i\), and suppose \(h_0<u<\min(m,2L_0)\). Put \(j=u-h_0\), \(r=(u-1)/2\), \(c=\lfloor u/4\rfloor\), and \(D_B=B-B^\sigma\). For \(Y=\Ind_{P/F}(\chi R)\) of \eqref{calc:253b}, let \(D=\det R\), and \(n\) be the norm of its odd compact coefficient for \(\psi_P^\circ\). All signed standard twists and the ground determinant agree exactly for the compact central character
\begin{equation}\label{calc:305a}
\fitmath{.86\linewidth}{\omega_\rho=B_T(D) K_n,\qquad
 K_n(\ell w)=\psi_P^\circ\!\left(\frac n{D_B}\frac{\delta w}{w}\right)
       \quad(w\in P^\times).}
\end{equation}
The pair consisting of this central character and the compact coefficient norm class determined by \eqref{calc:301d} is in bijection with the corresponding arithmetic determinant and norm class. Each pair of these matched fibers is nonempty and has the same finite cardinality.
\end{proposition}
\begin{proof}
Indeed \(j<i\), and \(3u<4h_0\): for \(m\ge4i\) use \(u<m\), and for \(m\le4i\) use \(u<2(m-2i)\). Thus \(j<u/4\), in particular \(j\le c\). The logarithmic derivative has product error of order at least \(i\) by \eqref{calc:298u}, while \(v_P(n/D_B)=-j\). This makes the phase in \eqref{calc:305a} a quadratic character, trivial on \(F^\times U_P^{j+1}\), since \(v_P(2)\ge i\). Its transport through \(\ell\) is multiplicative: the relative product precision \(\min(L_0,2\lfloor m/4\rfloor+2,m-2\lfloor m/4\rfloor)\) from \eqref{calc:301f} exceeds \(j\). It depends only on the norm class modulo \(U_P^{c+1}\).

For a ground scalar twist \(\mu\) of height \(h\) with raw midpoint \(C\) put \(\vartheta=\chi\mu_P\), \(M=\max(m,2h)-i\). Choose \(C=0\) for a tame twist. Then \(M\ge h_0>3u/4\). For a true normalized midpoint \(A\) of \(\vartheta\), \eqref{calc:273d}, \eqref{calc:273m} give
\begin{equation*}
\fitmath{.987\linewidth}{\frac{w(R\vartheta)}{w(\vartheta)w(D\vartheta)}
       =\psi_P^\circ(n/A).}
\end{equation*}
In detail the two field arguments \(1+g/A,1+p/A\) in \eqref{calc:273d}, with \(p=\Tr g\), are ordinary since \(M-u/2>u/4\). Their quotient gives the phase \(2n/A\) by the traces of \(g^2\) and \(p g\). The inverse norm factor gives \(-n/(A+p)\), with increment of order \(2M-u>M/2\); replacing its denominator by \(A\) costs order \(\ge2M-u-r>0\). Raw additive scaling cancels because the virtual determinant and dimension are trivial.

Take \(A=(B+C)(1+j_0)/s\), \(v_Pj_0\ge M-h\), as in the true-midpoint construction in \eqref{calc:304e}. For this general \(i\) the same bounds work: on grade \(k_M=\lfloor M/2\rfloor+1\), \(v_F\Tr t\ge\lfloor(k_M+i+1)/2\rfloor>h/2\) and \(v_FNt\ge k_M>h/2\), separating \(2h<m\) and \(2h>m\). Thus the additional norm phase has normalized dual coefficient of order at least \(-h\), or vanishes there. Also \(M-h\ge(L_0+1)/2\) and \(2h_0+(1-m)/2=(m+2L_0+1)/2>u\), since \(u<\min(m,2L_0)\). Equivalently \(h_0+(L_0+1)/2>u\). Hence replacing \(A\) by \((B+C)/s\) in \(n/A\) costs positive order. Its phase is exactly \(K_n(\gamma+C)\). Induction in virtual dimension zero and the actual quadratic standard comparison \eqref{calc:301a} now give \eqref{calc:258a} with the claimed central character, since \(K_n^{-1}=K_n\). Its scalar restriction is trivial and \eqref{calc:258a}, \eqref{calc:269b} also prove necessity.

For the inverse on the two invariants, the label map \eqref{calc:301a} preserves heights of quotients of any two labels of height \(\le r\). In fact the two arithmetic Mackey heights for \(\Ind(\chi D_1),\Ind(\chi D_2)\) are \(\Sw(D_1/D_2),L_0\), because \(r<L_0\). On the compact side the fixed-coefficient pair has Swan \(m+\Sw(B_T(D_1)/B_T(D_2))\), by \eqref{calc:268b}, including height zero. The squared local comparison identifies the two Swans. Now fix the compact central character \(\omega\). For all possible \(n\), the arithmetic determinants \(B_T^{-1}(\omega K_n^{-1})\) agree with \(B_T^{-1}(\omega)\) on \(U_P^{c+1}\), since \(j\le c\). By \eqref{calc:293a} choose one exact midpoint trace \(p\) for all of them. At this common trace \eqref{calc:301d} is a bijection of norm shells independent of the remaining determinant values. The given compact norm class therefore determines the unique arithmetic norm class, then \(K_n\), then the unique \(D\). Conversely \eqref{calc:301d}, \eqref{calc:305a} determine both compact invariants. For each such pair \eqref{calc:293a} gives \(2Q^{\lfloor(r+1)/2\rfloor}\) classes on either side, for residue cardinality \(Q\). The signed minimizing-label existence and its absolute sign above this endpoint still require proof.
\end{proof}

\begin{lemma}[Test labels throughout the split range]\label{calcs:E3.74}
In \eqref{calc:305a} take \(b=r\), or more generally \(b\ge r\) with \(2b+1<\min(m,2L_0)\). The latter permits \(b=(u+1)/2\) after an odd tame scaling. For every test label of height \(\le b\), \eqref{calc:304e} still holds, taking \(U_\chi(t)=\chi(1+t)\psi_{\rm raw}(-Bt)\) for \(v_Pt>0\). Its normalized midpoint is still \(\ell q(z)\) on \(U_E^{k_b}\), \(k_b=\lfloor b/2\rfloor+1\). Its polar character, for two midpoint centres \(x,y\), is
\begin{equation}\label{calc:305b}
\fitmath{.86\linewidth}{B_T(\beta_1\beta_2)(\ell w)/
  (B_T(\beta_1)(\ell w)B_T(\beta_2)(\ell w))
       =\psi_P^\circ\big((xy/D_B)\delta w/w\big).}
\end{equation}
In particular the test map is multiplicative under every height-\(\le c\) change of a height-\(\le r\) test. This last statement holds also for the dual test label \(B_T(\beta^{-1})^{-1}\).
\end{lemma}
\begin{proof}
Here are the precision bounds for the extension. With \(h_0=m-i\), one has \(3b<2h_0\), \(2b<h_0+L_0/2\) and \(b<3m/4-i\). The first follows as in \eqref{calc:305a} using \(2b<\min(m,2L_0)\), the other two from \(\min(m/2,L_0)\le(m/2+L_0)/2\). Put \(J=(L_0+1)/2\); the correction \(j_0=A/A'-1\) in \eqref{calc:304e} has order \(\ge M-h\ge J>b/2\). On grade \(M-b\) the trace and norm of an increment are ordinary for the ground twist: \(M-b+i>h\), and for \(2h<m\) use \(M-b=h_0-b>m/4>h/2\); for \(2h>m\) the difference \(M-b-h/2\) is positive at the least such \(h\) and increases thereafter. The Tate single variation with centre \(A+z\) still has identical middle sum at even \(M\), since the lower character is ordinary on the middle grade. Both \(j_0\) and \(k=z/A\) are in its ordinary range, since \(M-b>b/2\). In the calculation \eqref{calc:304e}, the errors in \(zk\) and in changing \(U_\chi(k)\) to \(U_\chi(z/A')\) have order at least \(h_0-2b+J>0\); the increment in the latter change has order at least \(h_0-b+J>h_0/2\), so the use of the ordinary law is valid. For the norm phase, \(v_F(CN(z/A'))\ge J-b\) and \(v_F(N(1+j_0)-1)\ge\min(J,\lceil(J+i)/2\rceil)>b-J\), using \(2J>b\) and \(3J+i>2b\). The \(zj_0^2\) term vanishes since \(2J>b\). This proves the individual value formula.

On a principal unit of grade \(l>2b-h_0\) the last two factors of \eqref{calc:304e} are one and the first has phase \((z^2/H)\delta w/w\): the error in \eqref{calc:298u} has order \(\ge h_0-2b+l>0\), and \(v_P(L_wz)\ge h_0-b+l>h_0/2\) when \(b\ge h_0/2\); for smaller \(b\) the latter bound already holds on principal units. In particular take \(l=k_b\) since \(3b<2h_0\). Removing the denominator costs \(L_0-2b+2k_b>0\). Restoring the ground component of the increment costs positive order since \(v_P\Tr(sz^2/H)\ge h_0-2b\) by \eqref{calc:301f}. The affine product precision exceeds \(b\), and \((m-b)/2>\max(i,\lfloor m/4\rfloor)\), so the additive phase transports as in \eqref{calc:304e}. This proves the midpoint assertion. For the polar formula divide the three Tate variations as in \eqref{calc:304d}. The high increment has order \(\ge2(M-b)>M/2\) and both low increments have order \(\ge M-b>b/2\). Replacing their denominators by \(A\) costs \(2M-3b>0\), and replacing \(A\) by \(A'\) in \(xy/A\) costs \(M-2b+J>0\). This proves \eqref{calc:305b}. If the two heights are \(r,c\), then \(v_P(xy/D_B)\ge h_0-r-c>0\), giving the asserted multiplicativity on centre fibers.

Fix a matched determinant and norm of \eqref{calc:305a}. As in \eqref{calc:301h} take \(g_*=q(g)\), with \(p_*=\Tr g_*,n_*=Ng_*\). One can choose a compact coefficient \(G_N\) with trace \(\ell p_*\), norm \(\ell n_*\). The normalized signed minimizing discrepancy depends only on the compact centre in \eqref{calc:295c}. At a fixed coefficient, every change of arithmetic field label with fixed determinant acts on this discrepancy through exactly the same field argument as a change of compact field label:
\begin{equation}\label{calc:305c}
\fitmath{.86\linewidth}{\vartheta\!\left((1+z/g)(1+t/(H+g))\right)
       =\vartheta(1+q(z)/g_*),\qquad t=(sz)^\sigma/s,}
\end{equation}
where \(\vartheta\) is the quotient of two arithmetic field labels. Thus the existence test is the multiplicativity of one normalized reference response on the finite compact centre group, followed by the absolute marked value.

For the coefficient, \eqref{calc:305b} at \(p\) gives the central midpoint \(\ell q(p)\); \(K_n\) is trivial on grade \(c+1\), and \(v_P(2n/H)\ge-j\ge-c\). Hence \(\ell p_*\) is an allowable exact trace. For the dual test the midpoint \(\ell(z-z^2/H)\) and \(\ell q(z)\) differ by order at least \(i+L_0-2r=1-j\ge-c\), so either is valid on grade \(c+1\). In degree \(\le c\) the shallow test has trivial discrepancy in \eqref{calc:304e}: \(L_0-2c>0\), \(h_0-2c>0\), and \(h_0-c>h_0/2\). Now run \eqref{calc:301h} for an additional height-\(\le c\) perturbation. Its compact label factors by \eqref{calc:305b}. For the comparison of the two norm arguments only precision \(>c\) is required. The relative errors for the high scalar and trace terms and the term \(2gz\) are \(\ge h_0-r>c\). For the conjugated norm term the relative error is \(\ge 2L_0-u+i>c\): if \(m\le4i\), use \(i\ge L_0/2>u/4\); if \(m\ge4i\), use \(2m-3i\ge5m/4>5u/4\). Thus \eqref{calc:301h} holds for every shallow perturbation, including at zero, proving the coefficient norm claim by \eqref{calc:301d}. Every representative in a compact centre fiber is reached by such a perturbation by \eqref{calc:301a}, \eqref{calc:305b} and the isometry of \eqref{calc:305a}.

For \eqref{calc:305c}, after multiplying out, the difference between the two arguments relative to the second is
\begin{equation*}
\fitmath{.987\linewidth}{\frac{g(z+t)+z(t-z)}{H(g_*+q(z))}.}
\end{equation*}
Here \(v_P(t\pm z)\ge v_P z+i\) and \(v_K(g_*+q(z))/2=-u/2\). The two errors have base orders at least \(h_0-r\) and \(h_0-2r+u/2\), both strictly larger than \(u/4\). The quotient \(\vartheta\) kills field grade \(r+1\), giving the equality. The affine field transport \(a+b'g_*\mapsto\ell a+(\ell b')G_N\) has relative base product precision \(>u/2\), by the two quadratic equations and \(\min(m/2,L_0)>u/2\). It identifies the compact unit quotient with the arithmetic one. Finally \(q\) maps the ball \(v_P z\ge-r\) bijectively to itself, since the difference of its quadratic part gains \(L_0-r>0\); these centres parameterize the quotient up to scalars. Equality in \eqref{calc:305c} applies to label quotients. The errors displayed there can still contribute to the full reference label, whose ordinary range starts at field grade \(r+1\) and whose conductor is \(u\). These contributions must enter the reference calculation.
\end{proof}

\subsection{Determinants and the multiplicative correction}

\begin{lemma}[Determinant evaluation at a fixed field argument]\label{calcs:E3.75}
Keep \eqref{calc:305a}--\eqref{calc:305c} and write \(j=u-(m-i)\), \(K=P[g]\), \(G=M_g\). After an odd tame scaling take \(b=(u+1)/2\) as in \eqref{calc:305b}, \(e=\varpi_P^{-b}\), \(S=G/e\). For fixed \(w=A_w+B_w B\in P^\times\), consider the norm-compatible polynomial character extending the scalar function \(\Delta_\beta(w)\) at \(z=ey\) by the rule of \eqref{calc:304f}. Its value on \(f=\det(I+tS)\) is
\begin{equation}\label{calc:305d}
\fitmath{.86\linewidth}{\Delta_D(w)K_n(\ell w).}
\end{equation}
\end{lemma}
\begin{proof}
Here and below the product of an additive polynomial character with \(f\mapsto\chi(f(eL))\) is understood as in \eqref{calc:304f}, with \(L=sB_w/w\) and \(c_w=(B^\sigma)^2B_w/(D_B^2w^\sigma)\). In the derivative part \(c_w N(e)(y^2-y\delta y/s)\) the derivative coefficient has order at least \(h_0-2b>-i\), since \(2b<m\). Thus this extension is available by \eqref{calc:300a}, and its values on positive-coefficient series are forced by the unramified unit tests.

In detail its determinant value divided by the actual \(\Delta_D(w)\), evaluated at the centre \(p=\Tr g\) by \eqref{calc:305b}, is
\begin{equation*}
\fitmath{.987\linewidth}{\psi_P^\circ\big(-c_w(n+n^\sigma)-2Ln\big)
             \chi\!\left(1+\frac{L^2 n}{1+Lp}\right).}
\end{equation*}
This follows from \(\tr(GG^\sigma)=Np-n-n^\sigma\), \(\tr G^2=p^2-2n\) and \(f(eL)=1+Lp+L^2n\). The doubled term has order at least \(i-j>0\). The last increment has order at least \(2h_0-u>h_0/2\); applying the true midpoint \(B\) of \(\chi\) and removing its denominator costs order at least \(2h_0-u-r>0\). Put \(\lambda=\delta w/w\). The remaining phase differs from \(K_n(\ell w)\) by
\begin{equation*}
\fitmath{.987\linewidth}{\psi_P^\circ\big(-c_w\Tr n+(sn/B)(\lambda^2-\lambda)\big)=1 .}
\end{equation*}
Indeed the exact ground exponent of the first term is \(-A_wB_w N(s/w)\Tr n\) by \eqref{calc:298u}; the second has ground exponent \(-A_wB_w\Tr((s/w)^2 n)\). Their sum is \(-A_wB_w\Tr(s/w)\Tr(sn/w)\). The exact identity \(\Tr(s/w)=A_w/Nw\) converts this back to the normalized exponent \(-n A_w^2 B_w/(Nw\,w)\), of order at least \(m-u>0\), by parity of the affine coordinates. This proves \eqref{calc:305d} at every argument, including each scalar.

There are matched relative labels with a prescribed ratio throughout the subgroup \(U_K^{2j+1}\). Write \(\mathcal D(W)=\psi_P^\circ(H^{-1}\tr(G^2W^{-1}\delta W))\) on this subgroup of field multipliers and use \(J_K\) for the affine field transfer of \eqref{calc:305c}. Then one may impose simultaneously
\begin{equation*}
\fitmath{.987\linewidth}{(\xi_N\circ J_K)/\xi=\mathcal D^{-1}\ \text{on }U_K^{2j+1},
   \qquad (\xi_N\circ J_K)/\xi=\Delta_D(K_n\circ\ell)\ \text{on }P^\times .}
\end{equation*}
This prescribes a bijection of the respective possible restrictions on these subgroups and leaves equal-size nonempty fibers. For \(W=I+T\) in the unit subgroup one has \(\nu(T)>j\). The normalized product defect for two such units gains at least \(i+\nu(T)+\nu(T')\), by the exact bilinear defect of \(\delta\) applied to the two increments. Conjugation in the trace disappears since the field multipliers commute with \(G\). Against \(G^2/H\) of order \(-i-j\), the residual error has positive order, and doubling the exponent also gives positive order. Hence \(\mathcal D\) is quadratic. On a scalar unit in the subgroup, \eqref{calc:305b} gives \(\Delta_D(w)=\psi_P^\circ((p^2/H)\delta w/w)\), while \(K_n(\ell w)=1\). The difference from using \(\tr G^2=p^2-2n\) costs positive order, since \(v_P(2n/H)\ge-j\).

On the required ordinary field subgroup \(U_K^{r+1}\), one has \(\nu(T)\ge(r+1)/2>u/4>j\). Replacing \(W^{-1}\delta W\) by \(\delta T\) costs positive order since \(L_0-u+2\nu(T)>0\). The derivative of \(\tr(G^2T)\) equals \(\tr(G^2\delta T)\) in this phase: the two other trace terms are equal by cyclicity and commutation of \(T,G\), hence their sum gains \(v_P2\); every Leibniz error gains \(i\). In either case the order after division by \(H\) is at least \(\nu(T)-j>0\). Further, replacing \(\delta\tr(G^2T)\) by \(\tr(G^2T)\) gives the same phase because the difference is a ground scalar of quadratic order at least \(-u+\nu(T)\) and \(v_P\Tr(s/H)\ge m-i\) by \eqref{calc:301j}. Thus the phase of \(\mathcal D\) on this ordinary group is \(\psi_P^\circ(\tr((G^2/H)T))\). This is precisely the ratio of the compact and arithmetic ordinary characters: the compact coefficient transports from \(g_*=g+g^2/H\), and both the affine product/trace and the trace additive characters have the precision in \eqref{calc:305c}, \eqref{calc:305b}. Since \(\mathcal D^2=1\), this is also its inverse. Extension of a character on \(P^\times U_K^{2j+1}\) to \(K^\times\), using \eqref{calc:293a} and \(J_K\), now proves the assertion in both directions. The remaining joint index is \([K^\times:P^\times U_K^{2j+1}]=2Q^j\).
\end{proof}

\begin{lemma}[Different depths and the descent power law]\label{calcs:E3.76}
Under \eqref{calc:305a} the central character alone
suffices at different depths. If $U$ is the element below,
the compact variation and the normalized arithmetic root are
both
\begin{equation}\label{calc:305e}
\fitmath{.86\linewidth}{\omega_\rho(U)^{-1}.}
\end{equation}
The pair conductor and Euler factor are given by
\eqref{calc:249b}. We retain the power law also for
the equal-depth calculation with the full field label.
\end{lemma}
\begin{proof}
For a different-depth test both slopes of \(Z=\chi(T'|_{W_P})^\vee\) equal \(\max(m,2\operatorname{depth} T')-i\ge h_0>u/2\), by quadratic restriction. On the compact side \eqref{calc:275a} splits the quartic pair into the two quadratic pairs at labels 1 and \(\omega_\rho\). For any first test label \(\alpha\) of height \(\le b<m/2\) the normalized compact quadratic pair equals \(\alpha(U)^{-1}\) for a fixed \(U\in E^\times\). For a ramified minimal test, including a scalar-dominant twist, this is exactly \(U=N_{E\otimes D'/E}(\gamma+C'+y')\) in \eqref{calc:274a}, with the same two minimal coefficients and scalar midpoint. That first-label calculation uses only the ordinary presentation and the unequal depths. For an unramified inducing test, write the dual parameter as induction of a character of the unramified quadratic \(F_2\). Then \(U=N_{EF_2/E}(\gamma+C')\) with its scalar midpoint \(C'\) over \(F_2\), zero at tame height. Indeed the signed quadratic comparison against such an induction, rank-two unramified lifting and \eqref{calc:258a}'s quadratic standard variation give inverse evaluation of the norm-pullback label at \(\gamma+C'\); the common unramified rectifier cancels. Over extensions splitting this test use the two scalar evaluations. In both cases \(U\) persists under the unramified extensions used for interpolation and under the odd tame steps preserving the ground coefficients, by \eqref{calc:287a} and trace/norm for a scalar midpoint.

On the dihedral calculation base put \(w=\ell^{-1}U\) and \(R(z)=w/(s^2P_X(z))\). The signed quadratic first-test variation and the high formula preceding \eqref{calc:283a} now give simply
\(\Lambda(1+z/X)=\psi_P^\circ(2z)\,\beta(R(z))\Delta_\beta(w).\)
This holds on the required unramified unit tests, using a split test there if necessary. Varying \(\beta\) at the fixed centre makes \(R(ey)-1\) coefficientwise of order \(\ge k_b\): the denominator divided by its constant term is an integral unit on the ball, and the same cleared-numerator and residue interpolation as \eqref{calc:300b} applies. Apply \eqref{calc:300a}, \eqref{calc:305d} to get
\begin{equation*}
\fitmath{.987\linewidth}{\Lambda(f(e/X))=\psi_P^\circ(2p)\,\xi(R(G))\,
                                   \Delta_D(w)K_n(U).}
\end{equation*}
The arithmetic normalized high root is \(D(s)^{-2}\psi_P^\circ(2p)\Lambda(f(e/X))^{-1}\xi(P_X(G))^{-1}\). Since \(R(G)P_X(G)=w/s^2\), it reduces to \(\omega_\rho(U)^{-1}\), exactly the required compact quadratic variation. This argument uses no prescribed values of the relative compact field label.

For descent it suffices to compare at the embedded ground arguments in these formulas. The coefficients \(g,G_N,B,C\) and the midpoints defining \(U\) remain allowable in the true lifts by \eqref{calc:287a}, \eqref{calc:300e} and ordinary tame trace. The two central characters of the true low quadratic lifts are norm pullbacks. At every embedded \(w\in P^\times\), \(B_{T_J}(D_J)(\ell w)=B_T(D)(\ell w)^{[J:F]}\): this is the norm law proof in \eqref{calc:301l}, which for the upper standard variation uses \(h_0>r\). The phase \(K_n\) has the same power law directly from its trace formula. At unequal depth the embedded value at $U$ suffices.
The normalized arithmetic ratio raises to the odd tower degree
by induction and \cite[4.9]{DeligneHenniart}, since the high slopes
exceed $u/2$. The compact power law follows from the central
evaluation above. The squared ground quadratic prefactor and the two-primary descent are as in \eqref{calc:301l}. For its tame/unramified normalization, twisting the low representation by a ground tame or unramified scalar leaves \(n,K_n\) and all principal-unit conditions unchanged; the scalar-twist law for \(B_T\) also follows from \eqref{calc:305b} at zero centre. This proves \eqref{calc:305e} over the ground field.
\end{proof}

\begin{lemma}[A multiplicative correction of the full field label]\label{calcs:E3.78}
In \eqref{calc:305a} there is an explicit extension of the character in \eqref{calc:305d} to all of \(K^\times\), including its odd valuations. It agrees with the full scalar correction, and yields a genuine compact field label. Its equality to the minimizing response in the critical band is a separate comparison.
\end{lemma}
\begin{proof}
We use the companion basis \((1,g)\), write \(G=M_g\), \(M=G/H\), \(d_0=L_0-u/2>0\), \(k_0=(B^\sigma)^2/D_B^3\), and conjugate matrix entries by \(\sigma\) in this fixed basis. For a field multiplier \(W\ne0\) put \(C_W=W^{-1}W^\sigma,\ A_W=I-C_W,\ B_W=C_W^{-1}-I\). Both increments have filtered order at least \(i\) by the entrywise quadratic ramification bound and the inverse order of a field multiplier. Put
\begin{equation}\label{eq:calculation-94}\equationalias{calc:305g}
\fitmath{.86\linewidth}{\begin{aligned}
 \mathcal C(W)={}&\chi\big(\det(I+M A_W)\big)\\
 &\cdot\psi_P^\circ\!\left(\tr\left[
   k_0 GG^\sigma B_W+H^{-1}G^2 A_W-(B/s)M A_W\right]\right).
 \end{aligned}}
\end{equation}
The determinant is a principal unit, since \(d_0+i>0\). This continuous function is a multiplicative character. On \(wI\) it is \(\Delta_D(w)K_n(\ell w)\), and on \(U_K^{2j+1}\) it is \(\mathcal D\). Thus \(\xi_N\circ J_K=\xi\mathcal C\) defines an allowed label at the compact coefficient of \eqref{calc:305c}. No generator or character-extension choice is required for this statement.

For multiplicativity take two field multipliers \(W,V\); a breve denotes conjugation by \(V^{-1}\) on the left and \(V\) on the right. Then \(C_{WV}=\breve C_W C_V\),
\begin{equation*}
\fitmath{.987\linewidth}{A_{WV}=\breve A_W+A_V-\breve A_W A_V,\qquad
 B_{WV}=B_V+\breve B_W+B_V\breve B_W .}
\end{equation*}
Since \(M,V\) commute, the product of the two character determinants in the denominator is the determinant of \((I+M\breve A_W)(I+M A_V)\). At \(WV\) the matrix differs from this product by \(E=-M\breve A_W(I+M)A_V\), of order \(\ge d_0+2i>h_0/2\). In the determinant ratio \(\chi\) is therefore ordinary. Its normalized exponent is \((B/s)\tr E\): replacing the near-identity inverse product by the identity costs at least \(2d_0+3i-h_0=i-j>0\); the quadratic determinant error also vanishes. The linear trace term \(-(B/s)\tr(M A)\) cancels the contribution with one \(M\), leaving \(-(B/s)\tr(M\breve A_W M A_V)\). The term \(H^{-1}\tr(G^2 A)\) is already additive at this precision because its product error has order \(L_0-u+2i=i-j>0\).

For the first trace term, use that \(G^\sigma\) commutes with \(V^\sigma=V C_V\), so \(V^{-1}G^\sigma V=C_VG^\sigma C_V^{-1}\). Its exact product defect, before multiplication by \(k_0\), is
\begin{equation*}
\fitmath{.987\linewidth}{\tr\big(G A_V G^\sigma C_V^{-1}\breve B_W\big).}
\end{equation*}
Indeed subtract the \(V\)-term first, then cyclically conjugate the \(W\)-term; the bracket remaining before \(\breve B_W\) is \(G^\sigma C_V^{-1}-C_VG^\sigma C_V^{-1}\). Replace \(G^\sigma\) by \(G\), \(C_V^{-1}\) by \(I\), and \(\breve B_W\) by \(\breve A_W\) in this trace. Every error gains a third \(i\) beyond \(v_Pk_0-u\), giving \(v_Pk_0-u+3i=i-j>0\). Also \(k_0=((B^\sigma/B)^2)(B/s)/H^2\); replacing the unit multiplier by one costs the same positive order. The resulting trace cancels the remaining determinant defect by cyclicity. This proves multiplicativity at arbitrary valuations.

At a scalar \(w\), \(A_w=1-w^\sigma/w\) and \(A_w/H=L_w\) in the notation of \eqref{calc:304e}; \(k_0B_w=c_w\) in the notation of \eqref{calc:304f}. Thus \eqref{calc:305g} is exactly the fixed-argument determinant calculation \eqref{calc:305d}. On \(W=I+T\) with \(\nu(T)>j\), \(\nu(A_W)\ge i+\nu(T)\). The \(\chi\)-determinant is ordinary and its linear trace cancels \(-(B/s)\tr(M A_W)\); its quadratic term has normalized order at least \(-j+2\nu(T)>0\). The \(H^{-1}G^2 A_W\) term has order at least \(\nu(T)-j>0\). In the remaining term, replace \(B_W\) by \(A_W\), \(G^\sigma\) by \(G\), and \(k_0\) by \(s/H\); errors have order at least \(\nu(T)-j>0\). Since \(sA_W=W^{-1}\delta W\), the result is exactly \(\mathcal D(W)\). The two restrictions and the ordinary comparison in \eqref{calc:305d} prove the compact-label assertion.
\end{proof}

\subsection{Minimizing signs and the split correspondence}

\begin{lemma}[The absolute minimizing sign]\label{calcs:E3.79}
Throughout \eqref{calc:305a}, the field label \(\xi_N\circ J_K=\xi\mathcal C\) gives equality of the absolute arithmetic and compact roots at the marked minimizing test.
\end{lemma}
\begin{proof}
Indeed use the marked calculation of \eqref{calc:301j}, retaining the full corrected compact central value at \(\gamma\). The two arithmetic Mackey terms are the ordinary value for \(R\) and the upper scalar formula for \(R\eta\) with midpoint \(H\); only \(L_0>u/2\) is needed for the latter. The arithmetic/compact quotient is
\begin{equation*}
\fitmath{.987\linewidth}{\Delta_D(B)K_n(\gamma)\,\psi_P^\circ(2p-p_*)\,
       \eta(\det(I+M))^{-1}\,\mathcal C(g_*).}
\end{equation*}
The raw induction constants and the raw square of \(w(\eta)\) cancel as in \eqref{calc:301j}. By \eqref{calc:305g} the product of the two field corrections is \(\mathcal C(Bg_*)\). Since \(BH=D_B^2\in F^\times\), this is \(\mathcal C(M)\mathcal C(I+M)\). We evaluate the full quotient, including its sign.

Put \(U=I+M, A=U^{-1}, L=M-M^\sigma, v=B/B^\sigma\), \(X=\tr(M-M^2)\). Then \(\nu L\ge d_0+i=h_0-u/2\), \(3\nu L>h_0\), \(2\nu L\ge h_0-j>h_0/2\), and \(i+2\nu L>h_0\). The first explicit additive phase is \(HX=2p-p_*\). In \eqref{eq:calculation-94} one has \(k_0GG^\sigma=(D_B/v)MM^\sigma\), \(H^{-1}G^2=HM^2\), and \(D_B/v=D_B-H\).

The two \(\chi\)-determinants times \(\eta(\det U)^{-1}\) combine into the \(\chi\)-value of
\(\det(I+L)\det(I+(I-A)L)\det(I-A L).\)
For \(W=M\) this is the factor \(\det(I+L)\). For \(W=U\), \(I-C_U=A L\), \(MA=I-A\). The final factor is \(\det U^\sigma/\det U\), since \(\eta=\chi/\chi^\sigma\). The linear part of the product of the three matrices is \(2(I-A)L\), of order at least \(h_0-j\). All its quadratic terms also have order at least \(h_0-j\). Thus the product determinant uses the true ordinary value of \(\chi\), and the quadratic determinant error of the product increment has order \(>h_0\). Its normalized exponent is
\begin{equation*}
\fitmath{.987\linewidth}{D_B\tr\big(2(I-A)L+L^2-(I-A)L A L\big)}
\end{equation*}
up to positive order. In expanding the product the additional doubled quadratic term \(-2L A L\) and the cubic term are negligible by the displayed bounds.

For the two explicit traces of \eqref{eq:calculation-94}, \(I-C_M=M^{-1}L\), \(C_M^{-1}-I=(M^\sigma)^{-1}L\), with the analogous formulas at \(U\). Their sum is the trace of
\((D_B-H) M(2I-A^\sigma)L+H M(2I-A)L-D_B(2I-A)L .\)
The leftover \(H M(A^\sigma-A)L\) after combining the first two terms is negligible: \(A^\sigma-A=A L A^\sigma\), and its order after multiplication is at least \(-L_0+d_0+2(d_0+i)=d_0+i-j>0\). In the remaining \(-D_B MA^\sigma L\), use \(A^\sigma=A+A L A^\sigma\), and replace the last \(A^\sigma\) in the quadratic term by \(A\) with error of order \(>0\). Adding the ordinary \(\chi\)-exponent and using \(A+MA=I\), the linear term becomes \(D_B\tr((2M-I)L)\). The other two mixed quadratic terms are both \(-D_B\tr((I-A)L A L)\), and their sum is negligible since \(i+2\nu L>h_0\). Only \(D_B\tr(L^2)\) survives.

Thus the absolute quotient has exponent \(HX+D_B\tr((2M-I)L+L^2)\). The trace term is \(-(X-X^\sigma)+2\tr(L^2)\), using \(M^\sigma=M-L\) and cyclicity. The doubled term again vanishes. The final phase is precisely
\begin{equation}\label{calc:305h}
\fitmath{.86\linewidth}{\psi_P^\circ\big(H(X-\delta X)\big)=1,}
\end{equation}
because \(D_B/H=s\), \(X-\delta X\in F\), and \(sH=D_B\) has trace zero. This fixes the absolute mark directly.
\end{proof}

\begin{proposition}[All minimizing signs above the endpoint]\label{calcs:E3.80}
Throughout \eqref{calc:305a}, the specific character \eqref{calc:305g} gives every absolute signed minimizing comparison. Thus at a fixed minimizing test the arithmetic and compact loci are in bijection with both determinant and norm invariants, all signed standard twists and all signed minimizing tests.
\end{proposition}
\begin{proof}
Here is the calculation in the critical band as well as below it. Keep the notation of \eqref{eq:calculation-94}, \eqref{calc:305h}, write \(\Psi=\psi_P^\circ\), and take a centre \(x\) of any test \(\beta\) of height at most \(r\). Set
\begin{equation*}
\fitmath{.987\linewidth}{y=x/H,\quad a=y-y^\sigma,\quad b_0=1-y-y^\sigma,\quad
 V=M+yI,\quad U=I+M-y^\sigma I=V+b_0 I,\quad
 J=M+M^2+(y+y^2)I.}
\end{equation*}
In fact \(t/H=-y^\sigma\) for \(t=(sx)^\sigma/s\). Write \(P=J(VU)^{-1}=I+T\), \(E=J-VU=-aM+y(y+y^\sigma)I\). The valuations give \(\nu(T)\ge i+v_Py\ge h_0-r>u/4>j\), since \(\nu(V)=d_0\), \(\nu(U)=0\), \(v_Py\ge d_0+1/2\). The ground scalar \(b_0\) lies in \(1+\pp_P^{i+v_Py}\). Take \(y=0\) for a tame test.

Write \(\mathcal C_z(W)\) for the matrix expression \eqref{eq:calculation-94} with \(G=zI\) in place of \(G\), leaving the test \(\chi,B,H\) fixed. If \(z\) is a centre of \(\lambda\) of height at most \(r\), then
\(\mathcal C_z(W)=\Delta_\lambda(\det W).\)
For verification put \(A_1=I-C_W, B_1=C_W^{-1}-I, m_z=z/H\). The scalar expression \eqref{calc:304e} uses \(1-\det C_W=\tr A_1-\det A_1\) and \((\det C_W)^{-1}-1=\tr B_1+\det B_1\). The scalar \(\chi\)-argument differs from \(\det(I+m_z A_1)\) by \(-(m_z+m_z^2)\det A_1\). Its ratio is ordinary since \(v_Pm_z+2i>h_0/2\), and the denominator can be discarded in this difference since \(2d_0+3i>h_0\). In the remaining exponent the determinant terms are \(k_0zz^\sigma\det B_1-(z^2/H-D_B m_z)\det A_1\). Replace \(\det B_1\) by \(\det A_1\) and \(k_0zz^\sigma\) by \(D_B m_z^2\): the errors gain a third \(i\) with \(v_Pk_0-2r+3i>0\). Also \(v_P(z^2/H)+2i>0\). The result cancels the ordinary \(\chi\)-exponent, proving the identity. In particular \(\mathcal R=\mathcal C/\mathcal C_{-x}\) is a character of the field multipliers.

Put \(X=\tr(M-M^2)\). Before simplifying, the absolute arithmetic/compact quotient at the test \(\Ind(\chi\beta^{-1})\) is
\begin{equation*}
\fitmath{.987\linewidth}{\Psi\big(H(X-2y^\sigma-2y^2)\big)\,
 \mathcal R(J)\,\xi(P)\,
 \beta\big(\det J/(\det V\det U^\sigma)\big)\,
 \chi(\det U^\sigma/\det U).}
\end{equation*}
Indeed the two Mackey field arguments, relative to the mark, are \((1+x/g)(1+t/(H+g))\); the compact field argument uses \(1+q(x)/g_*\) by \eqref{calc:305c} and the true dual test midpoint. Their relative ratio is \(P\). The arithmetic \(\beta\)-argument is \(D_B^4\det V\det U^\sigma\) by \eqref{calc:301h}'s exact expression before approximation, whereas the compact one transports from \(D_B^4\det J\). At the latter argument the dual test discrepancy is \(\Delta_{\beta^{-1}}^{-1}\). The relative compact field correction combined with its scalar prefactor is \(\mathcal C(J)\), just as \(BH=D_B^2\) in \eqref{calc:305h}. Finally the high arithmetic norm character is \(\eta(\det U)^{-1}\). These are the same lower and upper rank-two formulas used for \eqref{calc:301k}, now with the full field and scalar arguments.

Factor \(J=P V U\). The factor \(\mathcal R(P)\xi(P)\beta(\det P)\) has exponent \(H\tr E\). Indeed its ordinary exponent is \(H\tr((M+M^2+yI-y^2I)T)\) by \eqref{calc:305d} and \eqref{calc:305b}; for the scalar discrepancy use \(\delta\det P/\det P\equiv\delta\tr T\) modulo order \(2\nu(T)\), then restore \(\tr T\) as in \eqref{calc:305b} using \(\nu(T)>j\). The trace term \(2Hy^2T\) has positive order. Now \(JT=E+ET\) and \(-u/2+2\nu(T)>0\). Write \(A=U^{-1},D=V^{-1},P_0=VA=I-b_0A\), \(L'=V-V^\sigma=U-U^\sigma=M-M^\sigma+aI\). The other \(\beta\)-factor contributes \(Hy\tr(A L')\), because \(\nu(L')\ge\lambda=d_0+i=h_0-u/2>u/4\) and \(2\lambda>r\). It remains to compute \(\mathcal R(V)\mathcal R(U)\chi(\det U^\sigma/\det U)\).

Its three determinant factors for \(\chi\) are the determinants of
\begin{equation*}
\fitmath{.987\linewidth}{I+L'(I-yD L')^{-1},\qquad
 I+P_0L'(I-yA L')^{-1},\qquad
 I-A L'.}
\end{equation*}
This follows by dividing each \(\mathcal C\) determinant by the determinant with \(M=-yI\). Here \(\nu(yD L'),\nu(yA L')\ge\lambda\), \(3\lambda>h_0\), \(2\lambda\ge h_0-j>h_0/2\), and \(2\lambda+i>h_0\). The linear term of the product is \((I+P_0-A)L'=[2(I-A)+(y+y^\sigma)A]L'\), of order at least \(h_0-j\). The determinant thus uses the ordinary law of \(\chi\). In addition to the linear term, its normalized exponent is \(D_B\) times the trace of
\(yL'DL'+yP_0L'AL'+L'P_0L'-L'AL'-P_0L'AL'.\)
All terms of degree at least three in the displayed small increments have order \(>h_0\).

To collect the explicit traces of the two ratios, use \(MM^\sigma-y y^\sigma I=M V^\sigma-y^\sigma V\), \(M^2-y^2I=(M-yI)V\), and \(k_0HH^\sigma=D_B-H\). On adding the ordinary determinant linear term, the \(D_B\)-part of the trace is
\begin{equation*}
\fitmath{.987\linewidth}{\tr\left(\big[(M-y^\sigma I)(I+P_0^\sigma)-A\big]L'
                   -y^\sigma L'(D^\sigma+A^\sigma)L'\right).}
\end{equation*}
This uses \(V(D^\sigma+A^\sigma)=I+P_0^\sigma+L'(D^\sigma+A^\sigma)\). The accompanying \(H\)-part is negligible. Its coefficient before \(L'\) is
\begin{equation*}
\fitmath{.987\linewidth}{M(P_0-P_0^\sigma)-y(I+P_0)+y^\sigma(I+P_0^\sigma)
                     +y^\sigma L'(D^\sigma+A^\sigma).}
\end{equation*}
For the first term use \(A^\sigma-A=AL'A^\sigma\) and \(-L_0+d_0+2\lambda=d_0+i-j>0\). For the middle difference use \(v_P(y-y^\sigma)\ge i+v_Py\), or \(\nu(P_0-P_0^\sigma)\ge\lambda\). For the final term the bound even with \(D^\sigma\) is \(-L_0+v_Py+2\lambda-d_0\ge2\lambda-L_0>0\).

In the \(D_B\)-part use \(M-y^\sigma I=U-I\) and \(P_0^\sigma=P_0-b_0 A L'A^\sigma\). The linear contribution becomes
\begin{equation*}
\fitmath{.987\linewidth}{\big[2M-I+aI-(y+y^\sigma)A\big]L'.}
\end{equation*}
In the quadratic terms replace \(A^\sigma,D^\sigma,y^\sigma\) by \(A,D,y\), respectively. The first two inverses change by relative order at least \(i\) and so does the scalar; for the possible \(D\)-term use \(v_Py-d_0>0\) and \(2\lambda+i>h_0\). The contribution \(-yL'DL'\) cancels the first quadratic term of the determinant. The remaining terms under the trace are
\([-b_0(I-A)+y(P_0-I)-P_0]L'AL'+ L'(P_0-A)L'.\)
In these quadratic terms \(b_0\) may be replaced by one and \(P_0\) by \(I-A\), since \(v_P(b_0-1)\ge i\); doubled terms likewise disappear. The result is \(\tr(L'^2-yA L'A L')\).

Combine the terms involving \(A L'\) with the remaining \(\beta\)-phase. Put \(l=1-\det U^\sigma/\det U\), so \(l=\tr(A L')-\det(A L')\). In \(Hy\tr(A L')-D_B(y+y^\sigma)\tr(A L')\) the trace can be replaced by \(l\), since \(2\lambda>r\). In \(-D_B y\tr((A L')^2)\) the trace can be replaced by \(l^2\), using \(2\lambda+i>h_0\), \(3\lambda>h_0\). Now \(l+l^\sigma=-l^2/(1-l)\), so these three terms have the same phase as \(Hy l-D_B(y^\sigma l-y l^\sigma)\). For every scalar \(z\), \(\Psi(Hz)=\Psi(D_B(z-z^\sigma))\), since \(sH\) has trace zero. The remaining exponent is therefore \(D_B(y-y^\sigma)(l+l^\sigma)\), of positive order because \(2\lambda+i>h_0\). This cancels the entire contribution involving \(A L'\).

Subtract the exponent already evaluated at \(y=0\) in \eqref{calc:305h}. The \(H\)-part becomes \(H(-2y^\sigma+2y y^\sigma-a\tr M)\) by \(E\) above. In the \(D_B\)-part substitute \(L'=L+aI\), \(L=M-M^\sigma\), into \(\tr((2M-I)L'+L'^2+aL')\). The difference is \(2a\tr M-2a+3a\tr L+4a^2\). The ground term \(2y y^\sigma\) vanishes in the \(H\)-phase, and \(-2Hy^\sigma\) cancels \(-2D_B a\) by the same trace-zero identity. For \(p_0=\tr M\), the phase of \(Ha p_0\) equals that of \(D_B(2a p_0-a\tr L)\), since \(a^\sigma=-a\). What remains is \(4D_B(a^2+a\tr L)\), of positive order by the bounds on \(a,L\). Hence the absolute quotient at every centre equals that at the mark, namely
\begin{equation}\label{calc:305i}
\fitmath{.86\linewidth}{1 .}
\end{equation}
Uniqueness in both directions on the marked locus follows from \eqref{calc:301e}, compact minimizing separation, and the determinant-and-norm bijection with equal fiber sizes \eqref{calc:305a}. It remains to compare equal-depth tests with \(u/2<d\le m\).
For the midpoint \(c\) of order \(-d\) used below, the increment
of \(1+q(g)/c\) has \(K\)-order \(2d-u\).
Thus \(u/2<d\le u/2+j\) is precisely the part where
the restriction to \(U_K^{2j+1}\) in \eqref{calc:305d} does
not suffice. We will use the full character on the entire interval.
\end{proof}

\begin{lemma}[Interpolation of the full field character]\label{calcs:E3.81}
There is a determinant interpolation for the full character \eqref{calc:305g}, including on units shallower than the cutoff in \eqref{calc:305d}. We use the scaled setup of \eqref{calc:305b}, \(e=\varpi_P^{-b}\), \(b=(u+1)/2\), \(2b<m\), \(b<L_0\). Let \(w(z)=1+z/c+z^2/(Hc)\) with \(-v_Pc=d>b\). The character on scalar unit linear factors with values \(\Delta_\beta(w(ey))\) has a multiplicative extension to polynomial series, compatible with the unramified norm tests of \eqref{calc:300a}. On the desired positive determinant it takes the value
\begin{equation}\label{calc:305j}
\fitmath{.86\linewidth}{\det(I+tG/e)\quad\longmapsto\quad \mathcal C_G(w(G)).}
\end{equation}
Here \(\mathcal C_G\) denotes the right side of \eqref{eq:calculation-94} with the indicated matrix \(G\). No derivative approximation on \(w(G)\) is required.
\end{lemma}
\begin{proof}
First extend \eqref{eq:calculation-94} to changes of integral matrix basis. Allow a matrix \(G_1\) of any size of entry order at least \(-b\). If \(L\in\GL_n(\OO_P)\) carries \(G_1\) to \(G_2=L^{-1}G_1L\), assign this change the value \(c(G_1,L)=\mathcal C_{G_2}(L)\) by the same determinant and trace expression. This obeys the composition law
\(c(G_1,L V)=c(G_1,L)c(G_2,V),\qquad G_3=V^{-1}G_2 V .\)
To verify it, perform the product calculation in \eqref{eq:calculation-94} in the last basis. The first term uses \(V^{-1}G_2V=G_3\), and the conjugated first term uses the exact identity \(V^{-1}G_2^\sigma V=C_VG_3^\sigma C_V^{-1}\). Thus the determinant defect is still \(-M\breve A_L(I+M)A_V\), now with \(M=G_3/H\), while the exact defect in the first trace is \(\tr(G_3 A_V G_3^\sigma C_V^{-1}\breve B_L)\). The other two trace defects and their cancellations are exactly those proved in \eqref{eq:calculation-94}. The estimates there now use \(\nu(M)\ge L_0-b>0\), \(L_0-b+2i=m-b>h_0/2\), and \(2(L_0-b)+3i-h_0=m-2b>0\); likewise \(v_Pk_0-2b+3i=m-2b>0\). In any dimension every term of degree at least two in a determinant increment has twice its lower order bound, so the ordinary determinant reduction is valid in the stated dimensions. In particular if \(W\) commutes with \(G_1\), comparing the two composites \(WL=L(L^{-1}WL)\) proves
\(\mathcal C_{G_1}(W)=\mathcal C_{G_2}(L^{-1} W L).\)
The same comparison uses filtered orders when \(L\) is an isometry between two fixed weighted bases, provided \(L^{-1}L^\sigma-I\) has order at least \(i\) in the new basis. All expressions in the calculation are then in the last filtration, and conjugation transports the preceding estimates isometrically. The diagonal rescaling used below satisfies this condition.

For \(f\in1+t\OO_P[t]\) of degree \(n\), take an integral companion matrix \(S_f\) of \(X^nf(-1/X)\), and set \(\mathcal R(f)=\mathcal C_{eS_f}(w(eS_f))\). Both nonconstant coefficients of \(w(ey)\) have positive order. Adding a zero eigenvalue has no effect. This prescription is multiplicative: the free polynomial module for the product of two monic polynomials has an invariant free submodule generated by the first polynomial, isomorphic to the module for the second, with quotient the module for the first. An integral basis adapted to these two free modules puts its companion in block triangular form. The basis invariance just proved and the product and sum rules for determinants and traces of triangular blocks give the result, also for repeated factors.

For clarity, this character extends continuously to \(1+t\OO_P[[t]]\) in the coefficient topology, uniformly in the degree. Choose the companion with first row the signed coefficients and subdiagonal ones. At any fixed precision the inverses of \(w(eS_f),w(eS_f)^\sigma\) truncate geometrically, uniformly in matrix size. All matrix factors in the trace then use words in \(S_f,S_f^\sigma\) of bounded length. In the determinant the increment \((eS_f/H)(I-C_W)\) has uniformly positive entry order, so minors beyond a fixed size are negligible as well. In any of the trace words or monomials of such minors, the combined matrix entries form closed paths of bounded total length in the companion matrices. Each step either increases the coordinate index by one or resets it to one. A nonconstant closed path of length at most \(N\) visits only the first \(N\) indices. Each nonconstant matrix word in a determinant increment contains a companion step; identity steps may be omitted. Hence only boundedly many coefficients of \(f\), to bounded precision, enter the phase. Coefficients missing in smaller degrees may be padded with zeros by multiplicativity with the monic factor \(X\). This proves the asserted continuity and the extension by polynomial truncation.

The needed norm test is available without any change of basis over a ramified splitting field. In a finite unramified residue extension take a unit \(y\) whose residue generates the extension. Multiplication by \(y\) on the unramified extension of \(P\) is integrally similar to its companion, since the powers of its residue form a basis. Instead compute in the integral basis lifted from the unramified extension of \(F\), fixed by \(\sigma\). Entrywise conjugation represents the field conjugation in this basis. For the determinant of the scalar \(1+yt\) under the unramified norm, \(\mathcal R\) therefore computes the scalar value upstairs: the matrix determinant is the field norm and the matrix trace is the field trace, with \(\chi\) and the additive character pulled back in exactly these ways. This also holds at \(y+\varpi_P^a y'\) for every \(a\ge1\). These primitive-residue tests alone suffice for the uniqueness assertion on positive coefficients in \eqref{calc:300a}. Indeed modulo the next coefficient grade and any fixed truncation, the norms of the quotients of the two linear factors give the coefficient vectors of \(\Tr(\bar y' t/(1+\bar y t))\). Take a primitive element of residue degree at least the truncation length. The powers of \(\bar y\) occurring here are independent, and the nondegenerate finite-field trace pairing gives every such vector. Successive positive grades and continuity prove uniqueness. On each tested linear factor the scalar expression for \(\mathcal R\) is exactly \eqref{calc:304e}, \eqref{calc:305b} at the argument \(w(ey)\).

In fact the character commutes with all unramified
norms. Write \(\mathcal R_k\) for the construction over
\(P_k=Pk\) with \(k/F\) unramified, keeping \(e\) fixed.
To compare \(\mathcal R_k\) and \(\mathcal R\circ N_{P_k/P}\)
on series congruent to one modulo \(\pp_{P_k}\), perform
the preceding grade argument over \(P_k\) using a further
unramified extension \(k'/k\). Choose \(y\) with residue
generating the residue extension of \(k'\) over \(F\),
and with \([k':k]\) at least the truncation length.
The two characters agree on the norms to \(P_k\) of the
linear quotients above by transitivity: both parameters
have generating residue over both base fields.
The trace pairing over the residue field of \(k\) now
gives equality on all positive grades.

For an arbitrary polynomial of constant term one, factor
its reduction into irreducible factors normalized at zero.
Each factor lifts to a norm of \(1+yt\) from an unramified
extension of \(P_k\), with \(y\) a Teichm\"uller lift.
The two characters agree on such a norm too. Indeed
the residue of \(y\) generates the extension over \(k\).
Over \(F\) first take the unramified subextension generated
by this residue. The norm down to that subextension
simply raises \(1+yt\) to the relative degree, and the
corresponding scalar value is raised to the same power
by trace and norm. Apply the generating-residue calculation
there and use multiplicativity. The leftover quotient
is congruent to one modulo \(\pp_{P_k}\), so the first
argument applies. Continuity gives the result for series.

Finally the weighted \(S=G/e\) in \eqref{calc:305j} becomes an integral companion in the basis \((1,g/e)\), with trace \(p/e\) and norm \(n/e^2\). Its basis change from \((1,g)\) is diagonal and transports the weights to \((0,b-u/2)\). Its conjugation discrepancy is diagonal congruent to the identity in grade \(i\), so the filtered comparison just proved applies. The companion can then be read with the usual integral filtration since the algebraic expression for the value is identical. Its characteristic polynomial gives the required determinant \(f\), proving \eqref{calc:305j}.
\end{proof}

\begin{proposition}[The full signed split correspondence below the scalar Swan]\label{calcs:E3.82}
For an induced minimizing test, the remaining nonminimizing comparisons in \eqref{calc:305i} now also hold. In particular the entire family
\begin{equation}\label{eq:calculation-95}\equationalias{calc:305k}
\fitmath{.86\linewidth}{0<u<\min(m,2(m-2i))}
\end{equation}
has the full signed comparison at every test and the inverse on scalar-twist orbits. The new part here is \(m-i<u<\min(m,2L_0)\); use \eqref{calc:301m}, \eqref{calc:304f} below and at the endpoint.
\end{proposition}
\begin{proof}
For an equal-depth nonminimizing test $d>u/2$, use the
odd tame steps of \eqref{calc:301l}. Enlarge the
odd ramification index until $b=(u+1)/2<\min(d,L_0)$ and
$2b+1<\min(m,2L_0)$ in the scaled notation.
We use $\Phi,R_0$ of \eqref{calc:304f} with
$C=\ell c$ the true compact midpoint of height $d$,
$w=Bc$ and $V(z)=1+q(z)/c$. Both high slopes and both
auxiliary root heights exceed $b$ by the polygon in \eqref{calc:301l},
also at $d=m$. Norm interchange holds by the determinant
identity even for a double root. For the high character use
\eqref{calc:300e} or the common-group norm law.

On $z=ey$ for a unit $y$, the first test has compact centre
$\ell q(z)$ by \eqref{calc:305b}. Keep the full
discrepancy $\Delta_\beta(w)\Delta_\beta(V(z))$.
Both factors depend only on the centre. Varying the lower
test character and clearing denominators over unramified
residue extensions as in \eqref{calc:300b} puts
$R_0(ey)-1$ coefficientwise in grade $k_b$.
Divide by the polynomial characters of
\eqref{calc:305d} and \eqref{calc:305j}.
The remainder on linear factors is
$\Psi(2z-q(z)+z(R_0(z)-1))$. We apply the ordinary Newton sums
of \eqref{calc:300a} with the primitive-residue
norm argument just proved. At $f=\det(I+tG/e)$ we obtain

\(\Phi(f)=\Psi(2p-p_*)\,\xi(R_0(G))\,\mathcal C(Bc)\,\mathcal C(V(G)).\)
Writing $\Xi=(\xi_N\circ J_K)/\xi$, we have $\Xi=\mathcal C$
on the entire field by \eqref{calc:305g} and
\eqref{calc:305i}. Thus the two final factors give
\[
 \mathcal C(Bc)\mathcal C(V(G))
 =\frac{\omega_\rho(\gamma)}{D(B)}\Xi(c+q(g)).
\]
The compact prefactor is
$[D(B)\Delta_D(B)K_n(\gamma)]^{-1}=\omega_\rho(\gamma)^{-1}$.
Using $D(B)=D(s)^2D(H)$ and
$R_0(G)P_X(G)=H(c+q(g))$ in the two normalized roots of
\eqref{calc:304f} cancels the displayed factors exactly. Only $d>b$
was required, even when the argument is outside the ordinary
subgroup of \eqref{calc:305d}.

For descent, \eqref{eq:calculation-94} on an embedded multiplier raises to the
extension degree because all its matrix entries and $s,H$ are
ground elements, and the inducing and additive characters lift
by norm and trace. At $V(g)$ the relative labels have
the same power law by \eqref{calc:287a} since
$v(V(g)-1)=d-u/2>0$. Ground scalar values descend as in
\eqref{calc:305e}. Both normalized ratios take the
degree power by induction and \cite[4.9]{DeligneHenniart}, using
the strict slope gap. The squared quadratic prefactor and
two-primary normalization there give signed equality below.
Together with \eqref{calc:305a}, \eqref{calc:305i}, all tests agree. The common minimizing loci from \eqref{calc:249b}, the fixed-locus inverse of \eqref{calc:305i}, local converse, and moving a scalar twist between the inputs as in \eqref{calc:301l} give the full orbit-wise inverse in \eqref{calc:305k}.
\end{proof}

\begin{proposition}[A uniform construction in the split range]\label{calcs:E3.83}
For an induced minimizing test of break \(i\), the construction using the full correcting character \eqref{calc:305g} gives the signed correspondence and its inverse throughout \(0<u<\min(m,2(m-2i))\). The same determinant, scalar, and field-label formulas apply below, at, and above \(u=m-i\), using \(\max(0,u-(m-i))\) for subgroup indices. They preserve every signed scalar and rank-two factor on the full scalar orbits.
\end{proposition}
\begin{proof}
We now apply the same calculations for an induced minimizing
test on the whole interval below. We use
\eqref{calc:305a}--\eqref{calc:305c},
the scalar and ordinary restrictions in \eqref{calc:305d}
and the full character calculation
\eqref{calc:305g}--\eqref{calc:305j}
with

\begin{equation*}
\fitmath{.987\linewidth}{0<u<\min(m,2L_0),\qquad 3i\le m,\quad L_0=m-2i,\quad h_0=m-i.}
\end{equation*}
We use the marked type and its field label, \eqref{calc:253b}, Propositions~\ref{calcs:E2.7}--\ref{calcs:E2.9}, \eqref{calc:293a}, \eqref{calc:301a}, \eqref{calc:301d}, \eqref{calc:301e}, the quadratic factor and lift identities and the common minimizing locus.

\proofstep{1}{Height bounds and phase restrictions}\hypertarget{proofstep:5949788}{}  Allow \(j=u-h_0\) of either sign. We use \(j_+=\max(0,j)\) for subgroup indices, thus \(U_K^{2j_++1}\) and index \(2Q^{j_+}\) in \eqref{calc:305d}. Retain signed \(j\) in the estimates. Write \(\lambda=h_0-u/2=d_0+i\). The two inequalities \(u<m,\ u<2L_0\) imply \(3u<4h_0\) by comparing \(m\) with \(4i\). Hence
\begin{equation*}
\fitmath{.987\linewidth}{j<i,\quad j<u/4,\quad 3\lambda>h_0,\quad
 2\lambda=h_0-j>h_0/2,\quad 2\lambda+i-h_0=m-u>0 .}
\end{equation*}
In \eqref{calc:305a} the midpoint replacement costs at least \(h_0+(L_0+1)/2-u>0\). For \(j<0\) the \(K_n\)-phase vanishes identically. For \(j=0\), \(\delta w/w\) reduces to \(v_Pw\bmod 2\) since \(\delta\) extracts the \(B\)-component and \(v_PB=-m\) is odd. This gives precisely \eqref{calc:304a}, including the sign at odd valuations. In \eqref{calc:305b} use the definition of \(U_\chi\) on all positive grades, including \(h_0-b\), and for \(b>r\) apply \eqref{calc:301a} at \(2b+1\). The proof uses \(3b<2h_0,\ 2b<h_0+L_0/2\), both valid independently of \(j\). The norm shell and isometry argument is unchanged since \(j_+\le c\). In \eqref{calc:305c} both field product and phase transfer use precision \(>u/2\).

For the scalar restriction of \eqref{eq:calculation-94} write \(w=A_w+B_wB\). The ordinary determinant increment \(L^2n/(1+Lp)\) has order \(\ge 2\lambda\), and deleting \(Lp\) after linearization costs \(2\lambda-r>0\). In the last difference of \eqref{calc:305d} use \(s^\sigma=1-s\) and \(\delta w/w-1=-A_w/w\). The two ground exponents sum to \(-A_wB_w\Tr(s/w)\Tr(sn/w)\). Since \(\Tr(s/w)=A_w/Nw\) and \(v_PA_w,v_PB_w-m\ge v_Pw\), the final normalized order is at least \(m-u\). Thus the full restriction is \(\Delta_D K_n\) with the stated transfer. For a principal multiplier \(I+T,\ \nu T>j_+\), the determinant in \eqref{eq:calculation-94} is ordinary since \(\lambda+\nu T>h_0/2\). Its quadratic error costs \(2\nu T-j\) and the other remainders cost at least \(\nu T-j\). This gives \(\mathcal D\). For the ordinary group \(\nu T>u/4\) the inverse error costs \(L_0-u+2\nu T>0\). The trace derivation in \eqref{calc:305d} is valid since
\begin{equation*}
\fitmath{.987\linewidth}{\Tr(s/H)=(B+B^\sigma)/D_B^2,\qquad
 v_P\Tr(s/H)\ge h_0 .}
\end{equation*}
The omitted ground component costs at least \(\nu T-j\). This proves the ordinary restriction for either sign of \(j\).

\proofstep{2}{Minimizing signs}\hypertarget{proofstep:5952259}{}  The three product errors in \eqref{eq:calculation-94} have common lower bound
\(v_Pk_0-u+3i=2d_0+3i-h_0=m-u\).
The multiplicative formula therefore selects the whole label. In \eqref{calc:305h} the reduction to \(-D_B(X-X^\sigma)\) uses \(i+2\lambda>h_0\) to discard doubled quadratic terms. In \eqref{calc:305i} use the dual discrepancy \(\Delta_{\beta^{-1}}^{-1}\). When transporting the slightly changed centre use the norm contribution in the corrected low variation of \eqref{calc:301k}, even if its order is only \(u-r-c\). Equivalently retain both exact arguments until the product \(P=J(VU)^{-1}\) is formed. Here \(J-VU=-aM+y(y+y^\sigma)I\) and \(\nu(P-I)\ge h_0-r>u/4\), so the ordinary comparison just proved applies. The quadratic trace terms after the three determinants reduce to \(\tr(L'^2-yAL'AL')\) by cyclicity and \(2\lambda+i>h_0\). The identity \(l+l^\sigma=-l^2/(1-l)\) cancels the terms containing \(AL'\) as in \eqref{calc:305i}. Subtracting the value at zero leaves \(4D_B(a^2+a\tr L)\), of order at least \(2i+2\lambda-h_0>0\). Thus the absolute calculation and the fixed-locus inverse apply also to \(j\le0\).

In particular the extension on odd valuations agrees with
the preceding constructions. For \(j<0\) the calculation
on principal units works on every multiplier \(W\) since
\(\nu(A_W)\ge i,\ 2\lambda>h_0\), and the error bounds
with \(\nu T=0\) are at least \(-j>0\). This gives
\(\mathcal C=\mathcal D=\mathcal D^{-1}\) on \(K^\times\)
as in \eqref{calc:301j}. At \(j=0\) we can check the
scalar sign directly by putting \(W=BI\) in
\eqref{eq:calculation-94}, with \(G=M_g\). The determinant is
\(1+p/D_B+n/D_B^2\), ordinary since its increment has
order at least \(r+1\). The last trace term cancels
\(p\) in its exponent \(p+n/D_B\). The middle term is
\((p^2-2n)/D_B\) of positive order and the first is
\(\tr(GG^\sigma)/H^\sigma\) of trivial phase, since
\(\tr(GG^\sigma)\in F\) and \(s/H^\sigma=BB^\sigma/D_B^3\)
has trace zero. Thus \(\mathcal C(B)=\varepsilon_n\).
The principal and scalar restrictions leave only an
unramified quadratic ambiguity on \(K^\times\), resolved
by \eqref{calc:305h} at the same odd argument \(g_*\)
as in \eqref{calc:304b}.

\proofstep{3}{Companion interpolation for principal arguments}\hypertarget{proofstep:5953456}{}  In \eqref{calc:305j} take any argument \(w(z)=w_0(1+R(z))\) with \(w_0\in P^\times\) and \(R(ey)\) a polynomial with zero constant term and all coefficients of positive order. This includes constants, \(Bc(1+q(z)/c)\) and the fixed different-depth argument \(\ell^{-1}U\). We use the companion prescription there without separating the factors. The scalar \(w_0\) merely supplies \(w_0^\sigma/w_0\) in \(C_W\). Its difference from one has order at least \(i\). In the integral companion basis all determinant increments have order at least \(h_0-b>0\). The basis-change calculation uses \(m-2b>0\), so the triangular product proof works verbatim. A zero block contributes one because its coefficient matrix is zero. In each trace or nonconstant minor there is a companion step coming from \(G\) or \(G^\sigma\). Hence the bounded closed-path argument for continuity works also for a constant \(w\). In the unramified test choose the residue degree at least the truncation length and a generating residue. The trace pairing on its first powers gives every coefficient increment, and the lifted ground basis computes the entire discrepancy by norm and trace. At the desired determinant this proves directly
\begin{equation*}
\fitmath{.987\linewidth}{\Delta_\beta(w(z))\ \longmapsto\
                           \mathcal C_G(w(G)).}
\end{equation*}
This avoids any derivative interpolation of the discrepancy.

For $u/2<d\le m$ use the preceding choice of $b$ and the
high quotient and norm interchange following
\eqref{calc:304f}. We apply this rule once at
$w(z)=B(c+q(z))$. By multiplicativity its value is exactly
$\mathcal C(Bc)\mathcal C(V(G))$ above, so the same Newton
sums and normalization give the comparison. At different
depths take $w=\ell^{-1}U$ constant in
\eqref{calc:305e}. The identity
$R(G)P_X(G)=w/s^2$ is unchanged. For unramified induction
the two scalar evaluations after restriction multiply to the
norm, even at unequal scalar heights. Both arguments use
the strictly separated quotient before \eqref{calc:283a}
and the signed pair result as after \eqref{calc:304f}. The descent just
proved uses only the scalar law and the embedded principal unit
$V(g)$, so it applies to either sign of $j$.
\end{proof}

\chapter{Split marks at and above the middle depth}\label{ch:upper-split}

We continue the split case in the range $m\le u<2L$. Here
$2m+u$ is the minimum pair Swan conductor and $L=m-2i$ for an
induced test of least break $i$. We recover the relative character
by varying the minimizing test. The same norm correction must
then give the factors at unequal depths. The resultant calculation
supplies the comparison needed for the inverse.

\section{The relative character and the minimizing locus}\label{app:E4}\runningguide{Part \thepart\quad\S\thesection\qquad The relative character and the minimizing locus}

We begin by determining which changes of the field character
preserve both the standard factors and the factor at the fixed
minimum. Varying the minimizing polynomial detects the remaining
relative character.

\subsection{Recovery of the relative character}

\begin{lemma}[The first invisible relative digit]\label{calcs:E4.1}\label{calc:255k}
Fix marked data of \eqref{calc:254a} with \(u\ge m\), including the recursive labels and central character. Among field-label deformations trivial on \(F^\times U_D^2\), those preserving every signed scalar standard and the individual signed factor at the fixed minimizing mark form exactly the character dual of
\begin{equation}\label{eq:calculation-96}
\fitmath{.86\linewidth}{D^\times/(F^\times U_D^2\langle b,y\rangle).}
\end{equation}
\end{lemma}
\begin{proof}
At any datum of \eqref{calc:254a} with \(u\ge m\), fix the marked coefficients, the recursive approximant character, and a reference compact field extension as in \eqref{calc:255a}, \eqref{calc:257a}. Consider its deformations on the first principal grade and on valuation, holding the central restriction fixed. These are multiplication by characters of the finite group \(D^\times/(F^\times U_D^2)\); the recursion is unchanged since \(j\ge2\). Each gives an allowed marked field label: extend the simple character on field units by \eqref{calc:255a} and choose the valuation extension by \eqref{calc:257a}.

Since \(\beta=\varpi^{-a}b\) has valuation congruent to two modulo four and every nonzero ground scalar \(C\) has valuation divisible by four, \(\beta+C\) modulo \(U_D^2\) equals whichever summand has smaller valuation. The untwisted standard already forces the character to kill \(b\), and this suffices for every scalar by \eqref{calc:257b}. Equation \eqref{calc:262a} then imposes precisely triviality at \(y\), since \(g_\gamma(\beta)=\varpi^{-m}y\) and the other terms are fixed. This is an assertion about marked field labels and the indicated factors; it does not count distinct automorphic isomorphism classes.

Let \(q=|k_F|\). When \(\delta\ge3\), the order of \eqref{eq:calculation-96} is
\begin{equation*}
\fitmath{.987\linewidth}{\begin{cases}
 q/2,&v_E B(z)=(\delta+1)/2,\\
 q,&v_E B(z)>(\delta+1)/2 .
 \end{cases}}
\end{equation*}
To see this, before imposing \(b,y\) the group has order \(4q\), and their valuations \(2,\delta\) already generate the cyclic valuation quotient of order four. Relations on the valuation-zero part are generated, after removing ground scalars, by \(b^2\) and \(y^2/b\): their valuation relations \((2,0),(-1,2)\) generate the full kernel of \((h,k)\mapsto2h+\delta k\bmod4\) in \(\mathbf Z^2\). In \(b^2=(\Tr z)b-Nz+\varpi y\), the first and third terms relative to the nonzero ground term have orders at least two and \(\delta\), respectively. Consequently \(b^2\) imposes no first-grade condition when \(\delta\ge3\). In \(y^2/(A_1b)=1+A_0/(A_1b)+B(b)y/(A_1b)\) the first increment has even order at least two, and the last has order \(2v_E B(z)-\delta\). It contributes exactly one nonzero residue vector in the first case, and none in the second. A nonzero vector generates a subgroup of order two on the first dyadic grade.

At \(\delta=1\), use \(y\) as uniformizer and take its first residue digit as coordinate. The order of \eqref{eq:calculation-96} is
\begin{equation*}
\fitmath{.987\linewidth}{q/2^d,\qquad
  d=\dim_{\mathbf F_2}
       \langle\,\overline{-\varpi/Nz},\,\overline{B_1/A_1}\,\rangle
           \quad\text{in }k_F.}
\end{equation*}
Now \(A_1\) is a unit, and the same two relations have exactly the indicated leading first digits by the displayed quadratic equations. The first vector is always nonzero. This exact count identifies which first-grade characters still require additional signed rank-two probes even after the compact reconstruction, the full family of scalar standards, and the comparison at the original minimizing mark.
\end{proof}

\begin{proposition}[Recovery of labels by moving minimizing tests]\label{calcs:E4.2}\label{calc:255l}
Let \(1<m\le u<2m\), with \(m,u\) odd. Fix the marked
quartic coefficient, recursive data, central character and
a reference compact extension. The minimizing tests obtained
by varying the maximizing quadratic polynomial separate all
field-label deformations trivial on \(F^\times U_D^j\),
where \(j=(u+1)/2\). For \(u>m\) this includes the deformations
trivial on \(F^\times U_D^{u-m}\). This is a separation
assertion. Realization of an arithmetic table with the
specified signed values requires a further comparison.
\end{proposition}
\begin{proof}
In the strict range \(u>m\), the ambiguity in extending the
principal character of Lemma~\ref{calcs:E2.2} with fixed
central restriction consists of characters trivial on
\(F^\times U_D^{u-m}\). Since \(u-m<j\) these are included
in the assertion, in particular the first-grade ambiguity
of Lemma~\ref{calc:255k}. At \(u=m\) we use only the
extension from the recursive grade \(j=(m+1)/2\) in
Proposition~\ref{calcs:E2.1}. In both cases \(j\le m\),
\(\delta=2m-u\) is odd and the absolute formula
\eqref{calc:262a} applies.

Write \(I=((F+Fb)/y)\cap\pp_D\). For \(x\in I\) there is a unique ground affine polynomial \(d_x\) with \(d_x(b)=yx\). Take \(f_x=f+\varpi d_x\). The element \(y_x=f_x(b)/\varpi=y(1+x)\) still has valuation \(\delta\). Thus \(f_x\) is maximizing and Eisenstein by \eqref{calc:247a}; the new coefficient and its basis are allowed in \eqref{calc:254a}. Explicitly the affine perturbation is strictly deeper at \(b\) than \(f(b)\), which preserves the Eisenstein constant and degree. 

\proofstep{1}{The recursive character at a moving polynomial}
Write \(Z,Z_x\) for the two actions of the quadratic
uniformizers on \(D\) in \eqref{calc:254a}, and
\(\gamma=\varpi^{-a}Z,\ \gamma_x=\varpi^{-a}Z_x\).
Both \(Z,Z_x\) differ from multiplication by \(b\) in
grade at least \(2+\delta\) by \eqref{calc:247b}.
For the two fields \(E,E_x\) let \(B=\End_E(D)\),
\(B_x=\End_{E_x}(D)\). We claim that the recursive subgroup
\[
 H=(1+\frP_B^j)(1+\frP^{m+1})
   =(1+\frP_{B_x}^j)(1+\frP^{m+1})
\]
is unchanged and that its character \(\phi\) in
Proposition~\ref{calcs:E2.1} is obtained from an ordinary
quadratic label at \(\gamma_x\).

Indeed the substitution \(\iota:E_x\to E\) taking
\(a_0+a_1Z_x\) to \(a_0+a_1Z\) is an additive isometry.
On multipliers the difference at \(t\) has grade at least
\(2v_{E_x}t+\delta\), by the two valuation parities.
Applying this also to a product gives multiplicative
precision \(\delta\) in the quartic filtration.
Use \(1,y\) as basis over either field. The four ground
weights are \(0,2,\delta,\delta+2\) in both cases, and
the two coordinate maps differ from one another by a
relative error of grade at least \(\delta\), since only
\(Z_xy\) changes to \(Zy\). Thus entrywise substitution
sends \(X\in\frP_{B_x}^j\) to \(X_0\in\frP_B^j\) with
\(X-X_0\in\frP^{j+\delta}\). Since \(j+\delta\ge m+1\),
this proves the subgroup identity in both directions.

On \(1+\frP_{B_x}^j\) remove from \(\phi(1+X)\) the factor
\(\psi_F(\tr_F((\beta-\gamma_x)X))\), a character since
\(2j-u=1\). By the old recursive law the quotient is
\[
 \chi_E(\det_E(1+X_0))\,
 \psi_F\!\left(\tr_F(\gamma_x X-\gamma X_0)\right).
\]
Indeed the inverse in \((X-X_0)(1+X_0)^{-1}\)
can be omitted against \(\beta\) since \(2j+\delta=2m+1\).
Suppose \(\det_{E_x}(1+X)=1\). Then
\(t=\tr_{E_x}X=-\det_{E_x}X\) has order at least \(j\).
The trace transports exactly to \(\iota t\), and the
two products in the determinant transport with errors
of quartic grade at least \(2j+\delta\), as the row and
column weights cancel. Hence \(\det_E(1+X_0)\in U_E^{m+1}\).
The two ground traces in the phase are the traces of
\(\gamma_x t,\gamma\,\iota t\) on the common plane
\(F+Fb\). Their difference has grade at least
\(2j-2m+\delta=1\) there and therefore trace in \(\pp_F\).
The quotient is consequently trivial on the determinant kernel.

The determinant image is \(U_{E_x}^{\lceil j/2\rceil}\)
by the trace and determinant bounds and the first diagonal
entry. On \(U_{E_x}^a\) this diagonal lift is in
\(1+\frP^{m+1}\), so the descended character has the
ordinary law at \(\gamma_x\). Extend it to \(E_x^\times\)
and take the associated approximant \(\tau_x\). This gives
the required recursive character, and the construction in
\eqref{calc:248a} makes \(\tau_x\) a minimizing test.

\proofstep{2}{Recovering the deformations}

The choices at a given \(x\) can be kept identical for all deformations. To see this, put \(N=J\cap(1+\frP^j)\). It is normal in \(J\) since \(J\) normalizes the chain, and \(J=D^\times N\) by the defining sequence (here \(j\le m\)). Also \(D^\times\cap N=U_D^j\). Thus each \(\eta\) above extends to a character \(\widetilde\eta\) of \(J\) trivial on \(N\); let \(\Pi_\eta\) be obtained from \(\Lambda\otimes\widetilde\eta\). It restricts to the very same recursive data on the \(j\)-th group for every new approximant: this group is in \(N\), while the change on \(U_D^1\) is precisely the allowed field-character extension in \eqref{calc:255a}. In particular the very same approximant field character \(\chi_{E_x}\) can be used at \(\tau_x\) for the reference and deformation. This uses only the defining-sequence description of the fixed simple stratum used in \eqref{calc:248a}, \eqref{calc:255a}. The operators on \(1+\frP^m\) are unchanged, so \eqref{calc:257a} gives \(\lambda_{D,\eta}=\lambda_D\eta\) on odd valuations as well. The parity convention there is independent of the maximizing polynomial.

Define \(W_\eta(x)=w(\Pi_\eta\times\tau_x^\vee,\psi_F)/w(\Pi_1\times\tau_x^\vee,\psi_F)\). We apply the signed compact integral \eqref{calc:262a} at \(f_x\) to the two sources. The polynomial argument of \(\lambda_D\) is \(\varpi^{-m}y_x\); the actual \(\chi_{E_x}\)-value and the additive phase agree between numerator and denominator at that same test, with no comparison between different coefficient fields. Hence
\begin{equation}\label{eq:calculation-97}
\fitmath{.86\linewidth}{W_\eta(x)=\eta(\varpi^{-m}y(1+x))^{-1},\qquad
              W_\eta(x)/W_\eta(0)=\eta(1+x)^{-1}.}
\end{equation}
The units \(1+x\), \(x\in I\), generate the entire principal unit group modulo any fixed deeper unit group. For odd \(n\ge1\) the target valuation \(\delta+n\) is even; it occurs for a scalar \(\varpi^k\) or a monomial \(\varpi^k b\). Varying its scalar residue gives every digit at grade \(n\) after division by \(y\). For every even \(n\ge2\), choose \(x,x'\in I\) at orders \(1,n-1\). Since \(I\) is additive, a product of three tested units gives
\begin{equation*}
\fitmath{.987\linewidth}{(1+x)(1+x')/(1+x+x')
               =1+xx'/(1+x+x').}
\end{equation*}
Its leading grade-\(n\) digit runs through every nonzero residue. This includes \(n=2\) and also \(x'=-x\); the denominator is always a unit. Induction on unit grades now proves generation in the finite quotient. This proof imposes no condition on residue degree or absolute ramification. Thus the double ratios in \eqref{eq:calculation-97} recover every principal value of \(\eta\). The tame units are already ground units. Finally \(W_\eta(0)\) fixes the remaining valuation ambiguity: \(v_D(\varpi)=4\) and \(v_D(y)=\delta\) are coprime. This proves signed separation on the entire specified fiber.

For a proposed arithmetic table, \eqref{eq:calculation-97} gives a constructive compatibility test. Divide its values at \(\tau_x\) by the reference compact values, and normalize at \(x=0\). The reciprocals must respect all multiplicative relations between the explicit units \(1+x\) modulo the known subgroup, including ground units. If so they prescribe the unique residual principal character; the central restriction and the signed value at the original mark must in addition be consistent on valuation relations. For \(u=m+2\), once the restriction on \(U_D^{u-m}=U_D^2\)
has been fixed, the missing principal grade is one copy of \(k_F\).
The normalized signed ratios must then depend only on the digit
of \(d_x(b)\) at grade \(\delta+1\) and give an additive
character in that residue coordinate. Proving this for actual Weil candidates, selecting the correct extension in \eqref{calc:253c} when applicable, and verifying all the other test factors remain separate tasks.
\end{proof}

\begin{lemma}[The first-grade sign criterion]\label{calcs:E4.3}\label{calc:255m}
Assume \(u=m+2\), and use the reference source and minimizing probes of Proposition~\ref{calc:255l}. A proposed arithmetic-to-reference root table \(A(x)\) is realized by a field-label deformation trivial on \(F^\times U_D^2\) if and only if its normalized ratios define a character \(\lambda\) of \(U_D^1/U_D^2\) and the value at the reference mark satisfies
\[
 A(0)^{-4}=\lambda\!\left(b^2/(-N_{E/F}z)\right).
\]
The character is determined by its values on any residue-field basis over \(\mathbf F_2\). For \(m\ge5\), the ratio \(A(0)\) must be a fourth root of unity.
\end{lemma}
\begin{proof}
Suppose \(u=m+2\), so \(\delta=m-2\) is odd. Take the reference source and tests in Proposition~\ref{calc:255l}. For a proposed arithmetic table let \(A(x)\) be the arithmetic root divided by the reference compact root at the same test. Write \(c=\varpi^{-m}y\), and let \(H=U_D^1/U_D^2\). The following gives explicit necessary and sufficient equations to match the entire selected table by a deformation trivial on \(F^\times U_D^2\).

Set \(h=\lfloor(\delta+1)/4\rfloor\), \(\epsilon=((\delta+1)/2)\bmod 2\), and \(\theta=\varpi^hb^\epsilon/y\). Then \(v_D(\theta)=1\) and \([t]\theta\in I\) for every Teichm\"uller digit \(t\in k_F\). Fix an \(\mathbf F_2\)-basis \(t_1,\ldots,t_n\) of \(k_F\) and set \(s_i=A(0)/A([t_i]\theta)\). First require \(s_i^2=1\). For \(x\in I\), expand \(\overline{x/\theta}=\sum_i e_i t_i\) with \(e_i=0,1\). The complete normalized test is
\begin{equation}\label{eq:calculation-98}
\fitmath{.86\linewidth}{A(0)/A(x)=\prod_i s_i^{e_i}.}
\end{equation}
If \eqref{eq:calculation-98} holds, denote by \(\lambda\) the resulting character of \(H\). Besides \eqref{eq:calculation-98} there is exactly one absolute equation. Write \(T=\Tr z,\ N=N_{E/F}z\) and \(w=A(0)^{-1}\). Then
\begin{equation}\label{eq:calculation-99}
\fitmath{.86\linewidth}{w^4=\lambda\!\left(b^2/(-N)\right).}
\end{equation}
For \(\delta\ge3\) the right hand side is one. For \(\delta=1\) its argument is the nonzero first digit \(\overline{-\varpi/N}\) in the uniformizer coordinate \(y\). Thus for every \(m\ge5\) the ratio at the fixed mark must be a fourth root of unity. At \(m=3\) a fourth power of minus one is possible in the abstract character group.

Indeed \(G=D^\times/(F^\times U_D^2)\) is abelian. The subgroup \(H\) injects since ground principal units lie in \(U_D^4\), and \(G/H\) is cyclic of order four generated by \(c\). Put \(d=y^2/(A_1b)\). Its residue is one by the bounds of Lemma~\ref{calc:255k}. In \(G\), \(c^2=b d\), and \(d^2=1\) since \(H\) has exponent two. Thus \(c^4=b^2/(-N)\) in \(G\). From \(b^2=Tb-N+\varpi y\) the term \(Tb/(-N)\) has order at least two and the other increment has order \(\delta\). Every class in \(G\) has a unique expression \(c^j h'\) for \(0\le j<4\), \(h'\in H\). Hence \eqref{eq:calculation-99} suffices to extend \(\lambda\) with prescribed value \(w\) at \(c\). Now \eqref{eq:calculation-97} proves the equivalence with the desired signed table. If the scalar standard already prescribes \(\eta(b)=s\), its exact additional equation is \(w^2=s\lambda(d)\). All arguments of \(\lambda\) denote their first-grade classes. Structurally \(G\simeq C_4\times H\) for \(\delta\ge3\); for \(\delta=1\) it is \(C_8\times C_2^{n-1}\), since \(c^4\) is then a nonzero basis vector after a change of basis.

Only the original mark and \(n=[k_F:\mathbf F_2]\) explicit perturbations are needed to recover a possible residual character. Agreement at all other probes still requires \eqref{eq:calculation-98}, including constancy when the perturbation is changed by an element of valuation at least two. The Weil-side values still have to satisfy these equations.

Two of the relations have particularly simple probes. Put \(x_e=-\varpi A_1b/(Ny)\) and \(x_d=B(b)/y\). Both are in \(I\), including the zero perturbation if \(B=0\). Modulo \(\pp_D^2\), \(d-1\equiv x_d\) since \(A_0/(A_1b)\in\pp_D^2\) and \(x_d(d-1)\in\pp_D^2\). Also \(b^2/(-N)-1\equiv x_e\), using \(y-A_1b/y=y(1-d^{-1})\). Once \eqref{eq:calculation-98} holds, \eqref{eq:calculation-99} becomes \(A(x_e)=A(0)^5\), and the scalar standard equation becomes \(A(x_d)=sA(0)^3\).
\end{proof}

\subsection{Complementary polynomials and their inducing fields}

\begin{lemma}[Complementary maximizing polynomials]\label{calcs:E4.4}\label{calc:255n}
If \(\Phi=f(f-\varpi B)-\varpi^2A\) is the quartic presentation of \eqref{calc:254a}, then \(f^*=f-\varpi B\) is a second maximizing quadratic polynomial, and taking the monic quotient again recovers \(f\). The corresponding values satisfy \(yy^*=A(b)\). For the two recursive tests attached to the same compact source,
\[
\begin{aligned}
 w(\Pi\times\tau_f^\vee,\psi_F)w(\Pi\times\tau_{f^*}^\vee,\psi_F)
 ={}&\lambda_D(\varpi^{-2m}A(b))^{-1}\\
 &\cdot\chi_E(-\varpi^{-2m}A(z))\chi_{E^*}(-\varpi^{-2m}A(z^*)).
\end{aligned}
\]
\end{lemma}
\begin{proof}
We use the coordinates of \eqref{calc:254a}. The quartic polynomial has the exact presentation
\(\Phi=f(f-\varpi B)-\varpi^2 A,\qquad \deg A,\deg B\le1.\)
The monic quotient \(f^*=f-\varpi B\) on division of \(\Phi\) by \(f\) is again maximizing (it equals \(f\) if \(B=0\)). Indeed \(y^*=f^*(b)/\varpi=y-B(b)\), and \(v_D B(b)=2v_E B(z)\ge\delta+1\) (with the usual infinite valuation for zero). Thus \(y^*\) has order \(\delta\); the perturbation preserves the Eisenstein condition as in Proposition~\ref{calc:255l}. In its coordinates \(A^*=A\) and \(B^*=-B\). Dividing by \(f^*\) gives back \(f\), since the remainder \(-\varpi^2 A\) has degree at most one. In the quartic field one has \(y y^*=A(b)\).

Choose the recursive test independently at each mark using the same compact source \(\Pi\). For roots \(z,z^*\) of the two polynomials, write \(E=F[z], E^*=F[z^*]\) and denote the two recursive characters by \(\chi_E,\chi_{E^*}\). Multiplying \eqref{calc:262a} at these marks gives the
stated product formula. The additive phases cancel since the two linear coefficients are \(B_1,-B_1\). Formula \eqref{calc:257a} uses the same oriented field character \(\lambda_D\) on the two odd-valued arguments. No identification of \(E\) and \(E^*\) or of their recursive characters enters. The identity holds for all the marked data of \eqref{calc:262a}.

The involution on the varying marks of Proposition~\ref{calcs:E4.2} can be evaluated directly. Write \(f_h=f+\varpi h\) for \(h=h_0+h_1X\) with \(v_D h(b)\ge\delta+1\). Divide \(A-h(B+h)=c_h f_h + A_h\) with \(\deg A_h\le1\); here \(c_h=-h_1(B_1+h_1)\). Then
\begin{equation*}
\fitmath{.987\linewidth}{h^*=-B-h-\varpi c_h,\qquad
 \Phi=f_h f_{h^*}-\varpi^2 A_h .}
\end{equation*}
Indeed expanding the product before polynomial division gives \(\Phi=f_h(f-\varpi(B+h))-\varpi^2(A-h(B+h))\). Uniqueness of the monic quotient proves involutivity also for general \(h\). Both \(B_1\) and \(h_1\) have ground valuation at least \(\lceil(\delta-1)/4\rceil\), since the two terms of an affine polynomial at \(b\) have different valuation classes modulo four. Thus \(v_D(\varpi c_h)\ge4+8\lceil(\delta-1)/4\rceil\ge\delta+2\). In particular \(h^*\) is an allowed perturbation. In \(\pp_D/\pp_D^2\) the involution on \([h(b)/y]\) is translation by \([B(b)/y]\), since the residue characteristic is two.

For \(u=m+2\), fix a residual deformation \(\eta\) of Proposition~\ref{calcs:E4.2}, and let \(W(h)\) denote its signed compact ratio at \(f_h\) relative to the reference. Then every complementary pair satisfies
\(W(h)W(h^*)=\eta(b)^{-1}.\)
Indeed \((y+h(b))(y+h^*(b))=A_h(b)\) has order \(2\delta\equiv2\bmod4\). The coefficient of \(b\) in \(A_h\) is nonzero and its term is leading; the constant, if nonzero, has order at least two larger. Hence \(A_h(b)/(A_{h,1}b)\in U_D^2\), and \(\eta\) kills both \(A_{h,1}\) and \(U_D^2\). Apply \eqref{eq:calculation-97}. Consequently if an arithmetic table already descends to a first-grade character with the absolute valuation compatibility, its additional scalar calibration \(\eta(b)=s\) is equivalent to the single identity \(W(0)W(-B)=s^{-1}\), with \(W\) now the arithmetic/reference compact ratio. It then holds for every complementary pair. No arithmetic root identity is assumed in this criterion.

In fact at every \(u\) the field evaluation in the product is given by one scalar standard of height below \(m/2\). At \(f_h\), set \(C_h=\varpi^{-a}A_{h,0}/A_{h,1}\). The leading-term calculation gives
\(A_h(b)=\varpi^a A_{h,1}(\beta+C_h),\qquad v_D(C_h/\beta)\ge2 .\)
If \(v_F C_h<0\), take \(t=-v_F C_h\). Since \(v_D\beta=-2m\), the last inequality gives \(2t<m\). Extend \(x\mapsto\psi_F(C_h(x-1))\) from \(U_F^{\lfloor t/2\rfloor+1}\) to a character \(\mu\) of \(F^\times\); the displayed law is multiplicative there and nontrivial on grade \(t\). With \(C=C_h\), the first branch of \eqref{calc:257b} gives
\begin{equation*}
\fitmath{.987\linewidth}{\lambda_D(\beta+C_h)^{-1}=w(\Pi\mu,\psi_F)
      \psi_F(-\Tr_{D/F}\beta-4C)\,\mu(N_{D/F}(\beta+C)).}
\end{equation*}
If \(C_h=0\) or \(v_F C_h\ge0\), take \(\mu=1,C=0\) in this identity: the possible increment \(C_h/\beta\) lies on the ordinary field character domain \(U_D^{m+1}\), where \(\lambda_D(1+C_h/\beta)=\psi_F(4C_h)=1\) by the dyadic conductor-one normalization. Since \(\varpi^{-2m}A_h(b)/(\beta+C_h)\in F^\times\), its remaining field value is central. In particular at every \(u>m\), the product of two complementary minimizing-test ratios for a deformation in Proposition~\ref{calcs:E4.2} is exactly its scalar-root ratio at the indicated \(\mu\). This supplies a condition on Weil-side products using a specified scalar root at the same quartic parameter.
\end{proof}

\begin{proposition}[Transport of the first missing sign]\label{calcs:E4.5}\label{calc:255o}
Let \(T=\Ind_{P/F}\chi\) have inducing break \(i\), and assume \(u=m+2<2(m-2i)\). For the compact and split arithmetic references with the matching relative coefficient described below, first-grade field-label changes give the same normalized variations at all selected minimizing probes. Every first-grade character occurs, and the arithmetic change of the absolute marked sign can be matched by a compact valuation extension with fixed central restriction. This comparison is conditional on the initial reference and its deeper restrictions, and asserts no nonminimizing comparison.
\end{proposition}
\begin{proof}
Let \(T=\Ind_{P/F}\chi\) be a minimizing test of Swan \(m\) and inducing break \(i\). Assume \(u=m+2<2L_0\), \(L_0=m-2i\), equivalently \(m>4i+2\). Write \(a=(m+1)/2\), so \(a\ge2i+2\), \(u=2a+1\), and \(\delta=m-2\). Compare the compact reference of Proposition~\ref{calc:255l} with a split arithmetic reference \(Y=\Ind_{P/F}(\chi R)\) of \eqref{calc:253b}. Fix the odd quadratic coefficient \(g\) for the rank-two compact correspondent of \(R\) over \(P\), ordinary with respect to \(\psi_P^\circ(v)=\psi_F(\Tr_{P/F}(sv))\) of conductor one, \(v_Ps=-i\). Set \(K=P[g]\), \(v_Kg=-u\). Vary its field label by \(\vartheta\) trivial on \(P^\times U_K^2\). This fixes \(\det R\) and its coefficient. On the family of probes of Proposition~\ref{calcs:E4.2}, the change in the normalized arithmetic signed profile is an additive character of the compact digit \(x\bmod\pp_D^2\). Every first-grade character occurs. Moreover the arithmetic change in the absolute marked sign can always be matched by the compact field extension at fixed central restriction.

Indeed every minimizing quadratic is uniquely \(T_\beta=\Ind_{P/F}(\chi\beta^{-1})\) with \(\Sw_P\beta\le a\), where the inducing constituent near \(\chi\) is used. The distance bound in \eqref{calc:249a} is \(d\le a<L_0\). An irreducible restriction to \(P\), after division by \(\chi\), would have slope at least \(L_0\) by the conjugation law, giving pair Swan at least \(2i+2L_0>m+a\). In the split case the two character ratios have heights \(d,L_0\) for positive \(d<L_0\), by the Mackey formula and the conjugate ratio of \(\chi\); for \(d=0\) the near ratio is tame or unramified. Conversely every such \(\beta\) gives a minimizing test by \eqref{calc:249a}.

Identify \(E=P\) by \eqref{calc:259d} and orient the true raw midpoint \(c\) of \(\chi\) so \(v_P(c-\gamma)\ge1-a-i\) for \(\gamma=\varpi^{-a}z\). In Proposition~\ref{calcs:E4.2} affine evaluation at \(z\) has half the valuation of evaluation at \(b\). Hence \(v_Pd_x(z)\ge a-1\), with equality just for \(v_Dx=1\). Also \(v_P(\varpi d_x')\ge a\), by the opposite parities of the scalar and linear terms. Since \(v_P f'(z)=i+1\) and \(a+1>2(i+1)\), Hensel's lemma gives the unique nearby root \(z_x\in P\) of \(f_x\) with \(v_P(z_x-z)\ge a-i\), and
\(z_x-z\equiv-\varpi d_x(z)/f'(z)\pmod{\pp_P^{a-i+1}} .\)
The square of the increment has order at least \(2(a-i)>a+1\) and its product with \(\varpi d'_x\) also has order greater than \(a+1\). For the actual correspondent of this probe \eqref{calc:259d} similarly aligns its raw midpoint \(c_x\) with \(\gamma_x=\varpi^{-a}z_x\) to order \(1-a-i\). This orientation is the near constituent: the other conjugate of \(c\) differs at order \(-m+i<-a-i\), whereas an inducing constituent \(\chi\beta^{-1}\) with height \(\le a\) differs at most to order \(-a-i\) on \(U_P^a\), by raw trace duality. Both inducing characters are ordinary on \(U_P^a\). Thus a normalized midpoint \(w\) of \(\beta\) on that group satisfies
\begin{equation}\label{eq:calculation-100}
\fitmath{.86\linewidth}{w\equiv(c-c_x)/s\equiv
 \frac{\varpi^{1-a}d_x(z)}{s f'(z)}
                  \pmod{\pp_P^{1-a}} .}
\end{equation}
This is independent of the choice of approximant at the fixed \(f_x\). It is a \(k_F\)-linear isomorphism of the first graded pieces: multiplication by \(y\) takes the compact digit to grade \(\delta+1\), affine evaluation identifies this with \(P\)-grade \(a-1\), and the nonzero displayed scalar shifts this to grade \(-a\).

For the arithmetic calculation divide the signed response at each \(T_\beta\) by its response before varying \(R\), then normalize by the same quotient at \(T\). Mackey induction and the two odd quadratic scalar formulas \eqref{calc:287c}, \eqref{calc:265b} give the inverse of \(\vartheta\) on \((1+w/g)(1+w'/g)\) by the calculation \eqref{calc:301e}. Only the arithmetic part of that calculation is used. In detail, conjugate the upper summand so the two scalar twists are \(\beta\) and \((\chi/\chi^\sigma)\beta^\sigma\). Their field arguments are respectively \(g+w\) and \(g+A+t\), with \(A\) ordinary for \(\chi/\chi^\sigma\) at \(\psi_P^\circ\), \(t=(sw)^\sigma/s\). A true midpoint for the lower twist may be chosen, and its class at grade \(-a\) is given by \eqref{eq:calculation-100}; it is ordinary for the upper scalar midpoint calculation since \(a<L_0\). The low and high formulas leave only these field-label factors in the twist quotient. On normalization the second factor has argument \((g+A+t)/(g+A)\), which is scalar times \(1+w'/g\) with \(v_Pw'=v_Pw+2L_0-u\) by \eqref{calc:301e}. Thus \(v_K(w'/g)\ge1+2(2L_0-u)\ge3\), and \(v_K(w/g)\ge1\). The normalized result is exactly \(\vartheta(1+w/g)^{-1}\), including at the lower heights where it is one. As \(x\) varies, \eqref{eq:calculation-100} followed by division by \(g\) maps its digit isomorphically onto \(\pp_K/\pp_K^2\). Every character of that graded group extends trivially on \(P^\times U_K^2\) since \(P\) has no first unit grade in \(K\). Taking duals therefore matches every first-digit deformation of Proposition~\ref{calcs:E4.2}.

In the absolute quotient at \(T\) the changing factors evaluate inversely on \(g\) and \(g+A\). Their product is a fourth root of unity: \(K^\times/(P^\times U_K^2)\) is an extension of an order-two valuation quotient by an exponent-two principal grade. On the compact side \(t_0=\varpi^{-m}y\) has exact order four in \(D^\times/(F^\times U_D^2)\). Its valuation is odd. Also \(t_0^2/b\) has valuation divisible by four, so its square is ground modulo \(U_D^2\) by reducing a unit to its ground residue and squaring. Finally \(b^2/(-Nz)\in U_D^2\) follows from \(f(b)=\varpi y\), \(v_D((\Tr z)b/Nz)\ge2\) and \(\delta\ge5\). This proves the order assertion. Consequently a specified first-grade character and an arbitrary fourth root on \(t_0\) extend together, since \(t_0\) generates the valuation quotient. In Proposition~\ref{calcs:E4.2} choose the inverse of the absolute arithmetic quotient on \(t_0\). Conditional on one matching reference on the probes, this matches every indicated arithmetic deformation there both relatively and absolutely. The equality for an initial reference, including its deeper restrictions, is a separate existence condition. The argument here supplies no comparison at the nonminimizing tests.
\end{proof}

\begin{lemma}[The two inducing fields and their relative sign]\label{calcs:E4.6}\label{calc:255p}
Suppose \(u=m+2\) and \(m=4l+1\), where \(l\ge1\) is the break of the compact quadratic field \(E\). Let \(E^*\) correspond to \(\kappa_E\zeta\), with \(\zeta\) unramified quadratic. For the probe polynomial \(f_x=f+\varpi d_x\), set \(A_x=\overline{\varpi d_x(z)/f'(z)^2}\). Its actual Weil test is induced from \(E\) when \(\Tr_{k_F/\mathbf F_2}A_x=0\), and from \(E^*\) when that trace is one. The resulting probes distinguish the relative signs of the two arithmetic extensions; an absolute compact realization still requires a separate comparison.
\end{lemma}
\begin{proof}
Suppose \(u=m+2,\ m=4l+1\), where \(l\ge1\) is the break of the compact quadratic coefficient field \(E=F[z]\) at the reference mark of Proposition~\ref{calc:255l}. Write \(d=l+1=v_E f'(z)\), \(j=(m+3)/2=2d\), and \(\kappa=\kappa_{E/F}\). Write \(E^*\) for the ramified quadratic field with character \(\kappa\zeta\), where \(\zeta\) is unramified quadratic. For every probe polynomial \(f_x=f+\varpi d_x\) in Proposition~\ref{calcs:E4.2}, put
\begin{equation*}
\fitmath{.987\linewidth}{A_x=\overline{\varpi d_x(z)/f'(z)^2}\in k_F .}
\end{equation*}
This residue parameterizes the first unknown principal grade: affine substitution from \(b\) to \(z\) takes the order of each nonzero affine element to half its \(D\)-order (the constant and linear terms have distinct order classes). Since \(v_D y=m-2\), the additive map \(x\mapsto\varpi d_x(z)\) takes \(I\) onto \(\pp_E^{2d}\), and has order strictly greater than \(2d\) exactly when \(v_D x>1\). Thus \(A_x\) is additive and induces a residue-linear isomorphism of the first grade with \(k_F\).

The rank-two Weil test at \(f_x\) is induced from \(E\) for \(\Tr_{k_F/\mathbf F_2} A_x=0\), and from \(E^*\) for trace one. Indeed, write \(\varpi d_x(X)=a_xX+b_x\). Since \(v_E(\varpi d_x(z))\ge2d\) and the two possible orders have opposite parities, \(v_E a_x\ge2d-1>d\). Substitution of \(z+f'(z)H\) in \(f_x\), followed by division by \(f'(z)^2\), gives an integral monic quadratic reducing to \(H^2+H+A_x\). For trace zero it splits by Hensel's lemma, so the Eisenstein \(f_x\) generates \(E\). For trace one it generates the unramified quadratic extension of \(E\). The latter is the compositum of \(E\) and the unramified quadratic of \(F\), so the ramified field generated by \(f_x\) is \(E^*\). Both fields have break \(l\). To pass to the actual Weil inducing field, \eqref{calc:140b}, as recalled in \eqref{calc:259b}, bounds the least inducing break \(i_x\) by the compact break \(l\); in the primitive case it instead gives \(m/3\le l\), impossible here. Now \(m\ge4i_x+1\), so the common-coefficient theorem and the ordinary conjugacy/Hensel argument of \eqref{calc:259d} identify the least-break inducing field with the field defined by this ordinary coefficient. This argument of \eqref{calc:259d} uses only the quadratic level inequality \(m\ge4i_x+1\). Thus \(i_x=l\) and the asserted inducing fields are genuine.

Let \(Y,Y\kappa\) be the two extensions of any fixed admissible odd quartic in \eqref{calc:253c} at the reference test. Here \(L_0=m-2l\) and \(u=2L_0+1\), so \eqref{calc:253c} applies. For every probe \(T_x\) and its compact counterpart \(\tau_x\),
\begin{equation*}
\fitmath{.987\linewidth}{\frac{w((Y\kappa)\otimes T_x^\vee)}{w(Y\otimes T_x^\vee)}
   =\frac{w((\Pi\kappa)\times\tau_x^\vee)}{w(\Pi\times\tau_x^\vee)}
   =(-1)^{\Tr_{k_F/\mathbf F_2}A_x}.}
\end{equation*}
Indeed every test from \(E\) is fixed by \(\kappa\). Every test from \(E^*\) is fixed by \(\kappa\zeta\), so twisting by \(\kappa\) transfers an unramified quadratic twist to the pair. Both pair Swans equal \(2m+u\) by \eqref{calc:248a}, \eqref{calc:249a} and the local rank-two conductor comparison at the reference test. This odd Swan negates the unramified-twisted root, since both ranks and the additive-conductor contribution are even and inertia invariants vanish. The compact twist-transfer identity uses only the compact local factors and rank-two scalar covariance.

The compact twist is a deformation in the precise fixed fiber of Proposition~\ref{calcs:E4.2}. Its field multiplier \(\eta=\kappa\circ N_{D/F}\) fixes ground scalars. It kills \(U_D^2\): by \eqref{calc:255b} the discrepancy from the identified \(L\)-field multiplier has matrix order at least \(\delta+2=m=4l+1\); the determinant quotient is therefore in \(U_F^{l+1}\) by the period-four principal-minor bound. The other determinant is a norm through \(E\). The same two observations kill the remaining factors \(1+\frP_{\mathcal B}^{j}\) and \(1+\frP^m\) in the defining compact group. They also kill \(J\cap (1+\frP^j)\): in the factorization \(J=D^\times(1+\frP_{\mathcal B}^j)(1+\frP^m)\), membership in that intersection forces the field factor into \(U_D^j\). Thus the recursive action and the reference normalization are preserved. By Proposition~\ref{calcs:E4.2} the sign formula gives explicitly \(\eta(1+x)=(-1)^{\Tr A_x}\) and \(\eta(\varpi^{-m}y)=1\). A single trace-one probe distinguishes the two extensions and twisting gives the correct relative signs on every probe. Realizing the absolute profile of one extension by a compact quartic remains to be shown.
\end{proof}

\subsection{A common field and transport of the character}

\begin{lemma}[Maximizing quadratic fields]\label{calcs:E4.7}\label{calc:255q}
Suppose \(m\le u<2m\) and fix the marked quadratic coefficient field \(E\) with break \(l\), uniformizer \(z\), and polynomial \(f\). Put
\begin{equation*}
\fitmath{.987\linewidth}{a=(m+1)/2,\quad j=(u+1)/2,\quad K=(2m-u+5)/2=2a+2-j.}
\end{equation*}
For every ramified quadratic \(E'\ne E\), let \(l'\) be its break and \(c=\Sw(\kappa_E\kappa_{E'})\), including \(c=0\) for the unramified quadratic companion.
As \(g\) ranges over the minimal polynomials of uniformizers
of \(E'\), we have
\[
 \max_g v_E g(z)=l+l'-c+2.
\]
Thus \(E'\) occurs in a maximizing polynomial of
\eqref{calc:247a} if and only if \(l+l'-c+2\ge K\).
The reference field always occurs.
\end{lemma}
\begin{proof}
Indeed \eqref{calc:247a} gives the inequality \(v_E g(z)\ge K\), since \(\delta=2m-u\) is odd.

For a totally ramified biquadratic compositum \(M=EE'\), the relative break \(b'\) of \(M/E'\) is \(l+c-l'\) by the conductor-discriminant formula over \(F\) and transitivity of the different. Write \(z=A+B w\) for \(A,B\in E'\) in a uniformizer basis of \(M/E'\), and write \(\tau\) for its nontrivial relative automorphism. Since \(\tau|_E\) is nontrivial, \(v_M(z-\tau z)=2(l+1)\). Since \(v_M(w-\tau w)=b'+1\), it follows that \(v_M(Bw)=2(l+1)-b'=t=l+l'-c+2\), an odd number because \(B\in E'\). Thus \(v_M(z-A)=t\) and no scalar in \(E'\) can be closer. If \(l\ne l'\), then \(c=\max(l,l')\), while for \(l=l'\) total ramification gives \(c>0\). Consequently \(2<t<2(l'+1)\). Since \(v_Mz=2\), \(A\) is a uniformizer of \(E'\). Its conjugate differs from it by order \(2(l'+1)>t\); both roots of its minimal polynomial therefore contribute order \(t\), giving \(v_Eg(z)=t\). For any other polynomial each root contributes at most \(t\). For the unramified companion the maximum is \(2(l+1)\): the substitution of Lemma~\ref{calc:255p} shows that larger valuation forces splitting in \(E\), and a constant perturbation of \(f\) at \(E\)-order \(2(l+1)\) can prescribe any trace-one residue after division by \(f'(z)^2\). The perturbed polynomial is Eisenstein. The Hensel argument in Lemma~\ref{calcs:E4.6} applies for every \(m\).

At \(u\ge m\) these are all compact fields of minimizing test presentations in the following precise sense. Every minimizing test has a presentation by a maximizing polynomial, and every ordinary quadratic label on a maximizing coefficient gives a minimizing test. Indeed, by \eqref{calc:248a} the rank-two endo-class distance to the marked test is at most \((u-1)/4\) exactly at the minimum, since the quadratic pair Swan at distance \(t\) is \(m+2t\) by \S\ref{sec:normal}. By the truncation criterion there, the two truncated simple characters in realizations on the same full period-two chain intertwine at grade \(j\) exactly in this distance range. One may prove the required alignment here without a separate intertwining-implies-conjugacy theorem. Here \(a\le j\le m\), so both truncated groups are \(1+\frP_2^j\) and their characters are ordinary trace characters. After intertwining, allow initially two different period-two chains with radicals \(\frP_i\). Under the trace pairing the annihilator of the intersection of their grade-\(j\) lattices is the sum of the two annihilators \(\frP_i^{1-j}\). Thus there is one matrix \(Z_*\) with \(Z_*-Z_i\in\frP_i^{2a+1-j}\) for both scaled uniformizers \(Z_i\). The exponent is at least two. Consequently \(Z_*\) shifts each chain by one, has Eisenstein polynomial and generates the integer ring of its quadratic field. Every lattice in either chain is a fractional ideal in this same one-dimensional field space. The two chains agree up to translation. A conjugator consequently normalizes \(\frP_2^j\) and its left multiplier order, the chain order. Trace duality makes the condition \(\gamma'-\gamma\in\frP_2^{1-j}\). For the uniformizer matrices this is \(Z'-Z\in\frP_2^h\) with \(h=2a+1-j=K-1\). Write \(D_0=Z'-Z\). The perturbation of the trace has ground order at least \(\lceil h/2\rceil\); the perturbation of the determinant has ground order at least \(\lceil(h+1)/2\rceil\) by the adjugate identity (the adjugate of \(Z\) has order at least one) and the determinant bound for \(D_0\). Evaluating the new polynomial at \(z\) therefore gives \(v_Eg(z)\ge h+1=K\). Conversely put the uniformizer of a polynomial satisfying this bound in companion form on \(1,z\). The difference kills \(1\) and sends \(z\) to \(-g(z)\); this has matrix order at least \(h\), so the truncated trace characters agree, independently of the choice of ordinary field label. The polynomials satisfying the bound are exactly those in Proposition~\ref{calc:255l}.

In particular suppose \(m>4l\), set \(L_0=m-2l\) and take \(u=2L_0+2s+1\) with \(0\le s<l\). Then \(K=2l+2-s>l+2\), so the criterion forces \(l'=l\) and \(c\le s\). Conversely every quadratic \(\xi\) of Swan at most \(s\) gives the ramified character \(\kappa_E\xi\) of break \(l\) and its field occurs. Each such compact field is directly an inducing field. Its quadratic character is trivial on the determinant of the full extended type group, by the norm on the field and \(\lceil a/2\rceil\ge l+1\) on the ordinary matrix group. The signed quadratic correspondence respects this self-twist, so Clifford theory gives the induction. The conjugate ratio has height \(m-2l>l\), excluding any smaller inducing break. This describes the minimizing tests under the rank-two correspondence. For an arithmetic quartic with the matching minimum at the marked test, the same locus follows from \eqref{calc:249a}. For every displayed field \(P\) choose an actual minimizing inducing character \(\theta_P\). Then the tests induced from \(P\) are exactly
\begin{equation*}
\fitmath{.987\linewidth}{\Ind_{P/F}(\theta_P\beta),\qquad
                   \Sw_P\beta\le L_0+\lfloor s/2\rfloor .}
\end{equation*}
Here is the calculation for any maximizing field \(P\) of break \(l_P\) with \(m>4l_P\). We may replace the centre of the ball in \eqref{calc:248a} by any minimizer of Swan \(m\), by the ultrametric inequality for the rank-two distance. Use the rank-two conductor comparison in the proof of Proposition~\ref{calcs:E1.11}. Write \(L_P=m-2l_P\), let \(\sigma\) generate \(\Gal(P/F)\), and put
\[
 d=\Sw_P\beta,\qquad d'=\Sw_P(\theta_P\beta/\theta_P^\sigma).
\]
Restriction of the central test to \(W_P\) and induction of the two character quotients give the exact condition
\[
 2l_P+d+d'\le m+(u-1)/2 .
\]
The two centres have distance in character height \(L_P\). Indeed \(\Sw_P\theta_P=m-l_P\) by induction, and \(x\mapsto \sigma(x)/x\) maps grade \(L_P\) onto grade \(L_P+l_P\) and higher units into higher units. For a uniformizer \(w\), expand on \(1+tw^{L_P}\) with ground residue representatives \(t\), using that \(L_P\) is odd and \(v_P(\sigma w/w-1)=l_P\).
Thus for \(u<2L_P\) one needs \(\min(d,d')\le (u-1)/2\), with the other height equal to \(L_P\). For \(u>2L_P\) all \(d\le L_P\) work, and above \(L_P\) one has \(d'=d\). The bound is then \(d\le\lfloor(2L_P+u)/4\rfloor\) since \(u\) is odd. In the present case \(l_P=l\) this gives the displayed bound. Such changes preserve the irreducibility of the quadratic induction: \(\theta_P\) has height \(m-l=L_0+l\) and its conjugate ratio has height \(L_0\); at grade \(L_0\) the conjugate ratio of a change of height \(\le L_0+\lfloor s/2\rfloor<L_0+l\) is trivial by the gain \(l\) under conjugation. Conversely every minimizing test is induced from the field of a maximizing presentation by the preceding argument. Thus \eqref{calc:306l}'s description extends to the indicated range above \(m\). For a matching marked arithmetic quartic as above the signed values are computed by \eqref{calc:253d} in the odd quartic over each such field. Agreement with the corresponding compact signed values requires an additional comparison.
\end{proof}

\begin{proposition}[A common field for split label variations]\label{calcs:E4.8}\label{calc:255r}
Let \(T=\Ind_{P/F}\chi\) have inducing break \(i\), and assume \(m<u<2(m-2i)\). The compact quadratic field embeds in the quartic coefficient field \(D\) and identifies with \(P\) in the orientation of \eqref{calc:259d}. For the relative odd quadratic coefficient constructed below, changing the arithmetic and compact field labels by the same character of \(D^\times\), trivial on \(F^\times U_D^{u-m}\), produces identical signed variations at every scalar standard and every minimizing probe of Proposition~\ref{calc:255l}, including the original mark.
\end{proposition}
\begin{proof}
Let \(T=\Ind_{P/F}\chi\) have quadratic inducing break \(i\), and suppose \(m<u<2L_0\), where \(L_0=m-2i\). Thus \(\delta=2m-u>4i\), \(r=u-m>0\), \(h=(u-1)/2\ge a=(m+1)/2\), \(h<L_0\), and \(m>4i\). The compact quadratic field of \eqref{calc:254a} embeds inside the quartic coefficient field \(D\), and is the arithmetic inducing field \(P\) in the orientation of \eqref{calc:259d}. With the embedding below, a natural odd quadratic coefficient \(g\in D\) over \(P\) realizes simultaneous equality of label variations at all ground scalar standards and all the re-markings Proposition~\ref{calc:255l}. Specifically, fix any odd quadratic source of coefficient \(g\) over \(P\), let \(R\) be its local rank-two parameter, and set \(Y=\Ind_{P/F}(\chi R)\). Change its rank-two field label by \(\vartheta\) trivial on \(F^\times U_D^r\), and change the compact quartic field label by the very same \(\vartheta\) on \(D^\times\). For each of the indicated tests, the quotient after/before on the two sides agrees, including at the original minimizing test. This assertion concerns deformations; it does not choose an initial matching character.

Indeed \(v_D f(b)=\delta+4>4(i+1)\) and \(v_D f'(b)=2(i+1)\). For the latter identity, in \(f'(b)=2b-\Tr z\) the two orders are distinct modulo four, and half the smaller order is precisely \(v_P f'(z)=i+1\). Hensel's lemma gives the copy of \(P\) with root \(z\) satisfying \(v_D(b-z)=\delta+2-2i\). Orient \(\chi\) by \eqref{calc:259d}, take \(s\in P^\times\), \(v_Ps=-i\), giving the conductor-one character \(\psi_P^\circ=\psi_F\Tr_{P/F}(s\cdot)\), and write
\begin{equation*}
\fitmath{.987\linewidth}{\gamma=\varpi^{-a}z,\qquad g=(\beta-\gamma)/s,\qquad
 A_0=(\gamma-\gamma^\sigma)/s .}
\end{equation*}
Consequently \(v_Dg=-u\), \(v_PA_0=-L_0\); the odd valuation implies \(P[g]=D\). This is an actual odd-Swan compact coefficient over \(P\): multiplication by \(g\) on the period-two chain has simple level \(u\), since its negative order is odd and its field is totally ramified. Equivalently apply the ordinary quadratic construction in \eqref{calc:293a} at trace and norm of \(g\). Its norm has order \(-u\), its trace has order at least \(-h\) by trace integrality, and an ordinary character on \(U_D^{h+1}\) extends to \(D^\times\). The resulting extended quadratic type and the local rank-two theorem give \(R\) of Swan \(u\); \eqref{calc:253b} gives a marked arithmetic class. The initial extension can always be chosen to match the full determinant. For \(1+v\in F^\times\cap U_D^{h+1}\), \eqref{calc:255a} gives
\begin{equation*}
\fitmath{.987\linewidth}{\omega_\Pi(1+v)=\chi_E(1+v)^2\,
             \psi_F(\Tr_{D/F}((\beta-\gamma)v)).}
\end{equation*}
Indeed the matrix correction vanishes for a ground scalar. The relative trace phase of \(Gv\) equals the displayed one by \eqref{calc:254b} at \(X=vI\), since the matrix trace of the embedded compact quadratic coefficient is \(2\Tr_{P/F}\gamma\), just as in the field embedding. The signed local rank-two theorem gives \(\chi_E|_{F^\times}=\det T\). The ordinary character for \(g\) on \(U_D^{h+1}\) takes at this element exactly the displayed additive phase. It consequently extends together with \(\omega_\Pi/(\det T)^2\) on \(F^\times\) to a character of \(D^\times\). The resulting quadratic compact label has central character \(\det R\) on \(P^\times\), so \(\det Y=(\det T)^2(\det R)|_{F^\times}=\omega_\Pi\) by induction.

Let \(c\) be the true raw midpoint of \(\chi\) in \eqref{calc:259d}, \(v_P(c-\gamma)\ge1-a-i\). The true normalized midpoint for \(\chi/\chi^\sigma\) can be taken as \(A=(c-c^\sigma)/s\) on \(U_P^{a-i}\), the ordinary grade of its height \(L_0\). In fact, for \(v_Pv\ge a-i\) the increment in \((1+v)/(1+v^\sigma)\) has order at least \(a\) and is ordinary for \(\chi\). Replacing its denominator by one costs grade at least \(2(a-i)+i=m+1-i\), beyond the raw character, so the coefficient is as stated. The general inequality \(v_P(t-t^\sigma)\ge v_Pt+i\), from the ramified quadratic uniformizer basis, gives
\begin{equation}\label{eq:calculation-101}
\fitmath{.86\linewidth}{v_P(A-A_0)\ge1-a+i.}
\end{equation}
All minimizing arithmetic tests are uniquely \(T_\lambda=\Ind(\chi\lambda^{-1})\), \(\Sw_P\lambda\le h<L_0\), by the restriction and Mackey argument of Proposition~\ref{calc:255o} with bound \(h\). For the probe \(f_x=f+\varpi d_x\) of Proposition~\ref{calcs:E4.2}, \(v_Pd_x(z)\ge m-h\) since \(d_x(b)=yx\) and affine valuation at \(b\) doubles that at \(z\). Also \(v_P(\varpi d'_x)\ge m-h+1>i+1\). Thus \(v_P f_x(z)\ge m-h+2>2(i+1)\), and the near root \(z_x\in P\) satisfies \(v_P(z_x-z)\ge m-h+1-i\). Set \(\gamma_x=\varpi^{-a}z_x\), \(w_0=(\gamma-\gamma_x)/s\), and \(t_0=(s w_0)^\sigma/s\). The nearby inducing constituent is identified by \eqref{calc:259d} just as in Proposition~\ref{calcs:E4.5}: the other lies at raw order \(-m+i<-h-i\). A true normalized midpoint \(w\) of \(\lambda\) at its ordinary grade then satisfies \(v_P(w-w_0)\ge1-a\), by the restriction to \(U_P^a\) of the two raw inducing characters. This restriction is in the ordinary range of \(\lambda\) since \(h<m\). Put \(t=(s w)^\sigma/s\), so also \(v_P(t-t_0)\ge1-a\).

At this test the Mackey double product and the two rank-two formulas of \eqref{calc:301e} evaluate the unnormalized label quotient as the inverse of \(\vartheta(s^2(g+w)(g+A+t))\). The upper twist \((\chi/\chi^\sigma)\lambda^\sigma\) has height \(L_0>u/2\); the lower one has height at most \(h<u/2\). In the upper formula \(A+t\) is a true midpoint since \(\lambda^\sigma\) is already ordinary on \(U_P^{a-i}\). At the normalized additive character the lower field-label quotient is \(\vartheta(g+w)^{-1}\) by the ordinary standard formula and \eqref{calc:287c}. The upper one is \(\vartheta(g+A+t)^{-1}\); its determinant evaluation on the midpoint times the label on the unit increment equals the field evaluation, as in the first line of \eqref{calc:265b}. Returning to the raw trace additive character contributes \(\vartheta(s^{-1})\) in each factor, since the determinant of \(R\) changes by \(\vartheta|_{P^\times}\). Thus the displayed \(s^2\) is necessary even though the ground determinant is fixed. Replacing \(w\) by \(w_0\) changes the low argument relatively by \(D\)-grade at least \(u+2(1-a)=r+1\). At the upper argument its order is \(-2L_0\); replacing \(t\) by \(t_0\) there costs grade at least \(2L_0+2(1-a)=2L_0-m+1>r\) since \(2L_0>u\), and replacing \(A\) by \(A_0\) costs at least \(L_0+1>r\) by \eqref{eq:calculation-101}. Exact factorization in the common field now gives
\begin{equation*}
\fitmath{.987\linewidth}{s^2(g+w_0)(g+A_0+t_0)
  =(\beta-\gamma_x)(\beta-\gamma_x^\sigma)
  =\varpi^{-m-1} f_x(b)=\varpi^{-m}y(1+x).}
\end{equation*}
The arithmetic quotient is exactly the compact signed quotient Proposition~\ref{calcs:E4.2}, including \(x=0\). In particular no additional choice of absolute phase occurs in these deformations.

For a ground scalar \(\mu\) of height \(d\) and ordinary coefficient \(C\) (zero if tame), induction reduces the arithmetic quotient to the odd quadratic standard twist by \(\chi\mu_P\), of height \(M=\max(m,2d)-i>u/2\), as in \eqref{calc:259e}. A true normalized midpoint \(B\) of that character satisfies
\begin{equation*}
\fitmath{.987\linewidth}{B\equiv(\gamma+C)/s\pmod{\pp_P^{1-k}},
                       \qquad k=\max(a,d+1).}
\end{equation*}
Indeed \(k\) is in the ordinary range of \(\chi\mu_P\). On \(U_P^k\), \(\chi\) is ordinary at \(c\). For an increment \(v\) of this grade the two terms \(\Tr v\) and \(Nv\) in the norm increment have ground orders at least \(\lfloor(k+i+1)/2\rfloor>d/2\) and \(k>d\), respectively. The norm term vanishes in the phase and the trace gives the raw coefficient \(C\). Combining the resulting congruence with \eqref{calc:259d} proves the claim. The two orders \(v_P\gamma=-m\) and \(v_PC=-2d\) for a positive height are distinct, so \(v_D(g+(\gamma+C)/s)=-2M\). Replacing \(B\) by \((\gamma+C)/s\) in \(g+B\) costs relative \(D\)-grade at least \(2(M+1-k)\ge m+1-2i>r\), separating \(d<a\) and \(d\ge a\). The upper odd quadratic standard formula therefore gives exactly \(\vartheta(s(g+B))^{-1}=\vartheta(\beta+C)^{-1}\), again including the one additive rescaling in the induction from \(P\); the induction constants cancel. The last evaluation is the compact label quotient in \eqref{calc:257b}. This finishes all the asserted variation comparisons.
\end{proof}

\begin{lemma}[Transport of the full recursive field label]\label{calcs:E4.9}\label{calc:255s}
Keep \(m<u<2(m-2i)\), \(P=E\) with the nearby embedding \(z\in D\) of Proposition~\ref{calc:255r}, \(a=(m+1)/2\), \(\delta=2m-u>4i\), \(j=(u+1)/2\), and take \(s=z/f'(z)\), \(\gamma=\varpi^{-a}z\), \(g=(\beta-\gamma)/s\). Here \(D/P\) is an actual quadratic extension. Fix the quadratic compact mark with its field character \(\chi_E\). The full field-character prescription is
\begin{equation}\label{eq:calculation-102}
\fitmath{.86\linewidth}{\xi(t)=\lambda_D(t)/\chi_E(N_{D/P}t),
                        \qquad t\in D^\times.}
\end{equation}
It gives a bijection from the oriented compact field labels with the prescribed recursion to the ordinary quadratic field labels at \(g\) over \(P\). No root number is used to choose the initial character. In particular the parameter \(Y=\Ind_{P/F}(\chi R_\xi)\) has the required determinant, and Proposition~\ref{calcs:E4.8} compares its indicated signed variations. Absolute signed comparisons for \eqref{eq:calculation-102} require an additional identity.
\end{lemma}
\begin{proof}
For the proof keep the auxiliary field \(L/P\) of \eqref{calc:254a}, with basis \(1,Y_0\) and \(Y_0^2=A(z)+B(z)Y_0\), of \(L\)-valuation \(\delta\). Identify the filtered \(P\)-spaces by \(I(1)=1,\ I(Y_0)=y\) in \(D\). This map is a filtered isometry by opposite parities. The earlier map \(\ell\) is instead ground linear, sending \(z\) to \(b\). Write \(d_0=\delta-2i>0\). For every \(x\in L\) of order \(n\), we have
\(v_D(\ell x-Ix)\ge n+d_0\), and the difference
\(M^D_{\ell x}-IM^L_xI^{-1}\) has period-two matrix order
at least \(n+d_0\). The first follows on \(1,z,Y_0,zY_0\) from \(v_D(b-z)=2+d_0\) and the four different valuation classes. For the second use \(1,y\) over \(P\). The two multiplication matrices of \(y,Y_0\) agree on \(1\); on \(y\) their difference is \((b-z)(A_1+B_1y)\), of order at least \(2\delta+d_0\). Indeed \(v_D A_1=2(\delta-1)\), and \(v_D(B_1y)\ge4\lceil(\delta-1)/4\rceil+\delta\ge2\delta-1\). Thus the matrix error at \(Y_0\) has order at least \(\delta+d_0\). Multiplication by \(P\)-scalars is identical under \(I\); the two summands of \(x=X_0+X_1Y_0\) have opposite order parities. Finally the error from replacing \(Ix\) by \(\ell x\) satisfies the first bound.

Write \(t=\ell x\), \(T_L=\Tr_{L/P}x,\ T_D=\Tr_{D/P}t,\ B_L=N_{L/P}x,\ B_D=N_{D/P}t\). The matrix estimates imply
\begin{equation*}
\fitmath{.987\linewidth}{v_P(T_L-T_D)\ge\lceil(n+d_0)/2\rceil,\qquad
 v_P(B_L-B_D)\ge n+\lceil d_0/2\rceil .}
\end{equation*}
For the second bound use the two-by-two determinant difference. The adjugate of a matrix of order \(n\) has order at least \(n\), the trace of a matrix of order \(k\) has valuation at least \(\lceil k/2\rceil\), and the determinant of the error has valuation at least \(n+d_0\). Also \(v_P(T_D+B_D)\ge\lceil n/2\rceil\) for \(n\ge1\). At \(n\ge j\), the trace difference has order at least \(a\) since \(j+d_0=m+(\delta+1)/2-2i\ge m+1\). The norm error has order at least \(m+1-i\) since \(2j+d_0=2m+1-2i\). Hence
\begin{equation*}
\fitmath{.987\linewidth}{Q=\frac{N_{L/P}(1+x)}{N_{D/P}(1+t)}\in U_P^a,\qquad
 Q-1\equiv T_L-T_D\pmod{\pp_P^{m+1-i}}.}
\end{equation*}
In particular the denominator correction has the required order by adding the trace-difference bound and \(\lceil n/2\rceil\). The raw character \(\psi_F\Tr_{P/F}\) has conductor ideal \(\pp_P^{1-i}\). Since \(v_P\gamma=-m\), the ordinary quadratic mark therefore gives \(\chi_E(Q)=\psi_F\Tr_{P/F}(\gamma(T_L-T_D))\).

By \eqref{calc:254b}, \eqref{calc:255a} the additive factor in \(\lambda_D(1+t)\) is exactly
\(\psi_F(\Tr_{D/F}(\beta t)-\Tr_{P/F}(\gamma T_L))\). Dividing by \(\chi_E(N_{D/P}(1+t))\) now gives
\begin{equation*}
\fitmath{.987\linewidth}{\xi(1+t)=\psi_F\Tr_{D/F}((\beta-\gamma)t)
                =\psi_P^\circ\Tr_{D/P}(gt)
                 \quad(v_Dt\ge j),\qquad
           \psi_P^\circ(v)=\psi_F\Tr_{P/F}(s v).}
\end{equation*}
This is exactly the ordinary odd quadratic law. Conversely multiplying any full label with this law by \(\chi_E\circ N_{D/P}\) recovers \eqref{calc:255a} on all of \(U_D^j\); \eqref{calc:255a}, \eqref{calc:257a} allow its remaining unit and valuation extension. This proves \eqref{eq:calculation-102} in both directions at the fixed mark. The central restriction is \(\xi|_{F^\times}=\omega_\Pi/(\det T)^2\), since \(N_{D/P}(t)=t^2\) for \(t\in F^\times\), and rank two identifies \(\chi_E|_{F^\times}\) with \(\det T\). The local induction determinant formula in \eqref{calc:253b} gives \(\det Y=\omega_\Pi\).

There is also an inverse on the marked coefficients in this tower. Given \(P,z,\chi_E\) as above, a ramified quadratic \(D/P\) and \(g\in D\) of valuation \(-u\), set \(b=z+\varpi^a s g\). The perturbation has order \(\delta+2-2i>2(i+1)\); \(b\) is closer to \(z\) than the two conjugates of \(z\) are to each other. Thus \(F[b]\) contains \(z\) (Krasner's lemma) and then contains \(g\), whence it is \(D\). Also \(v_D f(b)=\delta+4\), and no affine perturbation at \(b\) can cancel this odd order, since \(v_D b=2\). This recovers the maximizing compact coefficient of \eqref{calc:247a}, \eqref{calc:254a} and inverts the construction of Proposition~\ref{calcs:E4.8}. These are inverse statements on the specified marked data; descent to classes still requires signed comparisons.
\end{proof}

\subsection{Residual ambiguity and the scalar discrepancy}

\begin{lemma}[The residual field-label ambiguity]\label{calcs:E4.10}\label{calc:255t}
Keep the marked coefficient, recursive data and central character of
Proposition~\ref{calc:255l}, with \(u>m\) and \(j=(u+1)/2\).
For any integer \(1\le r\le j\) fix the field label on \(U_D^r\).
Taking \(r=j\) allows all deformations preserving the given data.
Taking \(r=u-m\) fixes in addition the restriction in
Lemma~\ref{calcs:E2.2}.
Let \(K\) be the subgroup generated by the nonzero affine images
of \(E^\times\) in \(D^\times\). After imposing
every scalar sign and the original minimizing sign, the residual
field-label deformations are exactly the character dual of
\begin{equation}\label{eq:calculation-103}
\fitmath{.86\linewidth}{D^\times/(K U_D^r\langle y\rangle).}
\end{equation}
Its order is given by the explicit residue-grade count below. If \(r>\delta=2m-u\), then \(K U_D^r=K U_D^{\delta+1}\).
\end{lemma}
\begin{proof}
By \eqref{calc:255a} the recursive character prescribes the field
label on \(U_D^j\). Since \(r\le j\), the changes allowed here
are precisely the characters trivial on \(F^\times U_D^r\).
Each extends to the type group as in Proposition~\ref{calcs:E4.2},
including its action in the odd valuation class.
Write \(\delta=2m-u\), \(q=|k_F|\), and use \(b,y\in D\), \(z\in E\), \(Y\in L\) as in \eqref{calc:254a}. Write \(\iota(c+dz)=c+db\) for \(c,d\in F\). Let \(K\) be the subgroup of \(D^\times\) generated by the nonzero affine elements \(\iota(E^\times)\). In particular \(F^\times\subset K\). In either branch of \eqref{calc:257b} the change in a scalar standard is \(\eta(\beta+C)^{-1}\). Every negative-valued \(C\) occurs: for \(h=-v_F C\) extend \(x\mapsto\psi_F(C(x-1))\) from \(U_F^{\lfloor h/2\rfloor+1}\) to a ground character. It is multiplicative there and nontrivial on grade \(h\). For integral \(C\), \(v_D(C/\beta)\ge2m\ge r\), so the untwisted value already detects \(\eta(\beta+C)\). Up to a ground scalar every nonconstant affine element is of this form. Proposition~\ref{calcs:E4.2} at the original mark adds triviality at \(y\). The count below is for the specified field labels.

\proofstep{1}{Quotient count for \(r\le\delta\)}\hypertarget{proofstep:6012603}{} Assume first that \(r\le\delta\).  The filtered linear isomorphism \(\ell:L\to D\) induces a multiplicative isomorphism modulo \(U^r\). It preserves the equivalence relation since it preserves valuations of differences, and the relative multiplication discrepancy has order at least \(\delta\) by \eqref{calc:255b}. Since \(\ell(E^\times)=\iota(E^\times)\) and \(\ell Y=y\), \eqref{eq:calculation-103} becomes \(L^\times/(E^\times U_L^r\langle Y\rangle)\). Before dividing by \(Y\) its order is \(2q^{\lfloor r/2\rfloor}\). The valuation factor is two, tame units lie in \(E\), and \(E^\times\cap U_L^r=U_E^{\lceil r/2\rceil}\).

Let \(\sigma\) be the nonidentity automorphism of \(L/E\) and \(\rho=(\sigma Y)/Y\). Set \(k_n=v_L(1-\rho^n)-v_L(1-\rho)\), with value infinity if \(\rho^n=1\); \(\rho\ne1\) since \(v_LY=\delta\) is odd. The order of \eqref{eq:calculation-103} is
\begin{equation}\label{eq:calculation-104}
\fitmath{.86\linewidth}{2q^{\lfloor r/2\rfloor}/2^t,\qquad
           t=\min\{j\ge1:k_{2^j}\ge r\}.}
\end{equation}
Odd powers of \(Y\) have odd valuation. For even \(n\), write \(Y^n=V_n+U_nY\) in the \(E\)-basis \(1,Y\). Its even valuation implies \(V_n\) leads. The greatest approximation grade for \(Y^n/c\) with \(c\in E^\times\) is attained at \(V_n\), since the odd-valuation term cannot be cancelled by an element of \(E\). Subtracting the conjugate gives \(U_n=(Y^n-\sigma(Y)^n)/(Y-\sigma Y)\), so that grade is exactly \(k_n\). The ambient quotient is a finite two-group, proving \eqref{eq:calculation-104}.

For example, take \(F=\mathbf Q_2\), \(m=9,\ u=11\),
\(f(X)=X^2-2X+2,\ A(X)=8X,\ B(X)=0\).
Here \(v_E A(z)=7=\delta\), so \eqref{calc:254a} gives
a quartic field and \(Y^2=8z\). The class of \(Y\) has
order two by its odd valuation. The order in
\eqref{eq:calculation-104} is therefore \(q^3\) for
\(r=j=6\) and \(q\) for \(r=u-m=2\).

\proofstep{2}{Scalar generation above \(\delta\)}\hypertarget{proofstep:6014137}{} Assume now that \(r>\delta\).  All the further unit grades strictly above \(\delta\) are already generated by scalar tests, in the precise sense
\begin{equation}\label{eq:calculation-105}
\fitmath{.86\linewidth}{K U_D^r=K U_D^{\delta+1} .}
\end{equation}
Write \(x=c_x+d_xz\) and \(w=c_w+d_wz\) for nonzero elements of \(E\). The quadratic relation \(b^2=(\Tr z)b-Nz+\varpi y\) gives the exact identity
\begin{equation*}
\fitmath{.987\linewidth}{\frac{\iota(x)\iota(w)}{\iota(xw)}
      =1+\frac{\varpi d_xd_w y}{\iota(xw)}.}
\end{equation*}
Write \(s_x=v_D(d_xb)-v_D(\iota x)\), with infinity allowed. Since \(v_D(\iota x)=2v_E x\), the increment has order \(\delta+s_x+s_w\). Each finite \(s_x\) is zero or positive and congruent to two modulo four. For grades \(\delta+2+4k\) choose \(x=z\) and \(w=1+d z\), \(v_Fd=k\), \(k\ge0\). Varying the leading residue of \(d\) supplies every nonzero digit since \(\iota(xw)\) has leading term \(b\). For grades \(\delta+4+4k\) choose \(x=1+z\) and the same \(w\); the denominator now has leading term one. These cover all odd grades greater than \(\delta\). Ground units and elements \(1+d b\) supply every digit in each positive even grade, according as it is zero or two modulo four. Successive cancellation in the finite quotient modulo \(U_D^r\) gives \eqref{eq:calculation-105}.

There is exactly one extra residue vector at grade \(\delta\) coming from products of affine elements. Set \(v=1-\varpi y/(Nz)\), with \(Nz=N_{E/F}z\). If \(s_x=s_w=0\), the denominator in the product identity has leading term \(-(Nz)d_xd_w\). The increment therefore equals \(v-1\) through grade \(\delta\). If either \(s\) is positive the increment is already deeper. The class of \(v\) has order two modulo \(U_D^{\delta+1}\) and occurs by taking \(x=w=z\). Consequently modulo \(U_D^{\delta+1}\) the subgroup \(K\) consists precisely of the classes \(\iota(x)v^\epsilon\), \(\epsilon=0,1\). Products close by the displayed identity, and inverses close by its application to \(x,x^{-1}\). The two sets are disjoint: the difference of two distinct affine elements divided by either has even valuation, while \(v-1\) has odd valuation \(\delta\).

Put \(l=(\delta+1)/2\). Then \(|D^\times/(K U_D^r)|=q^l\). Indeed among affine representatives of fixed even valuation modulo \(U_D^{2l}\), the relative equivalence is exactly equivalence of their preimages modulo \(U_E^l\), by linearity and valuation preservation. After quotienting by \(F^\times\), their size is \([E^\times:F^\times U_E^l]\), whereas the ambient size is \([D^\times:F^\times U_D^{2l}]\). The ratio is \(2q^l\): the valuation indices give a factor two, and the factors from ground and tame units cancel, since \(\lceil 2l/4\rceil=\lceil l/2\rceil\). The additional class of \(v\) divides this ratio by two.

The remaining order of \(y\) can be evaluated by polynomial arithmetic over \(F\). For even \(n\) write uniquely
\begin{equation*}
\fitmath{.987\linewidth}{y^n=P_n(b)+Q_n(b)y,\qquad \deg P_n,\deg Q_n\le1,
      \qquad h_n=v_D(Q_n(b)y)-n\delta .}
\end{equation*}
We use \(h_n=\infty\) for \(Q_n=0\). The even-valuation term \(P_n(b)\) is leading. There is an exact criterion
\begin{equation}\label{eq:calculation-106}
\fitmath{.86\linewidth}{y^n\in K U_D^r
 \ \Longleftrightarrow\ 
 h_n>\delta\quad\hbox{or}\quad
 \left(h_n=\delta\ \hbox{and}\
   \overline{Q_n(b)/P_n(b)}=\overline{-\varpi/(Nz)}\right).}
\end{equation}
For comparison to a single affine element the greatest relative approximation grade is \(h_n\), attained at \(P_n(b)\), by the opposite valuation parities. If \(h_n=\delta\), any other affine approximation to this precision agrees with \(P_n(b)\) through that grade, again by parity. Multiplication by the single top class \(v\) removes exactly the digit in \eqref{eq:calculation-106}; at lower grades it has no effect. This proves both directions of \eqref{eq:calculation-106}. Odd \(n\) are excluded by valuation. Write \(t\) for the least \(j\ge1\) for which \eqref{eq:calculation-106} holds at \(n=2^j\); existence follows from the finite two-group order just proved. Then the order of \eqref{eq:calculation-103} is \(q^{(\delta+1)/2}/2^t\), independent of \(r\) beyond \(\delta\) for the given marked coefficient and relative unit data. At \(r=2\) the two formulas recover Lemma~\ref{calc:255k}. These counts locate the ambiguity that remains for the further signed minimizing probes; arithmetic existence still requires their phases.
\end{proof}

\begin{lemma}[The absolute discrepancy at a split mark]\label{calcs:E4.11}\label{calc:255u}
We use the embedded split reference of Proposition~\ref{calc:255r}--Lemma~\ref{calc:255s}, with \(\rho=\chi/\chi_E\), \(A_0=(\gamma-\gamma^\sigma)/s\), and \(V=N_{D/P}(1+g/A_0)\). For its induced arithmetic candidate,
\begin{equation}\label{eq:calculation-107}
\frac{w_F(Y\otimes T^\vee,\psi_F)}{w_F(\Pi\times\tau^\vee,\psi_F)}
=(\rho^\sigma/\rho)(V)=\rho(V)^{-2}.
\end{equation}
\end{lemma}
\begin{proof}
In Proposition~\ref{calc:255r}, Lemma~\ref{calc:255s} use the field \(P\subset D\) and the ordinary quadratic field label \(\xi=\lambda_D/(\chi_E\circ N_{D/P})\). Put \(r=u-m>0\), \(t=\delta-4i=2L_0-u>0\), and \(N=N_{D/P}\). We compute the discrepancy for
\(Y=\Ind_{P/F}(\chi R)\) at the original mark, using
the uncorrected character.

Indeed \(A=(c-c^\sigma)/s\) is an ordinary midpoint for \(\chi/\chi^\sigma\) on \(U_P^{a-i}\) by Proposition~\ref{calcs:E4.8}, and \(v_P(A-A_0)\ge1-(a-i)\). Therefore \(A_0\) itself is a true midpoint on the full ordinary group, not just an approximation in field arguments. Put \(n=Ng\), \(n_0=N(g+A_0)\). Factorization of the quartic characteristic polynomial over \(P\) gives
\begin{equation*}
\fitmath{.987\linewidth}{t_N=(\beta-\gamma)(\beta-\gamma^\sigma)=s^2g(g+A_0),\qquad
 f_\beta(\gamma)=s^2 n\,(s^2n_0)^\sigma,\qquad
 Nt_N=s^4 n n_0 .}
\end{equation*}
The degree-three coefficient of \(\Phi\) in \eqref{calc:254a} gives \(\Tr_{D/F}(\beta-\gamma)=\varpi^{1-a}B_1\). Substitution into the compact \eqref{calc:262a} yields
\begin{equation*}
\fitmath{.987\linewidth}{w_N=\xi(t_N)^{-1}(\chi_E^\sigma/\chi_E)(s^2n_0)\,
           \psi_F(2\Tr_{D/F}(\beta-\gamma)).}
\end{equation*}
On the arithmetic side \eqref{calc:253d}, conjugating its upper summand, gives the two odd-quadratic standard factors for \(R\) and \(R\eta\), with \(\eta=\chi/\chi^\sigma\). We use the lower standard formula at zero and the upper scalar formula at the true midpoint \(A_0\), with the raw additive rescaling of \eqref{calc:265b}. Their product is
\begin{equation*}
\fitmath{.987\linewidth}{w_A=\xi(t_N)^{-1}\eta(N(1+g/A_0))^{-1}\,
           \psi_F(2\Tr_{D/F}(\beta-\gamma)).}
\end{equation*}
Here \(w_P(\eta,\psi_F\circ\Tr_{P/F})^2=1\) since \(\eta^\sigma=\eta^{-1}\) and \(\eta(-1)=1\); the induction constant is already accounted for in \eqref{calc:253d}. Also \(s^2n_0=(\gamma-\gamma^\sigma)^2 V\), with the square in \(F^\times\). This proves the first equality in \eqref{eq:calculation-107}. The relation \(\rho|_{F^\times}=\kappa_{P/F}\) follows from the determinant of \(T\) and its compact central character; thus \(\rho(V^\sigma V)=\kappa_{P/F}(N_{P/F}V)=1\), proving the second equality.
\end{proof}

\begin{lemma}[The scalar discrepancy of the relative reference]\label{calcs:E4.12}\label{calc:255v}
In \(m<u<2(m-2i)\), use the embedded relative reference with \(\Delta=\chi_E/\chi\), field label \(\xi=\lambda_D/(\chi_E\circ N_{D/P})\), and arithmetic candidate \(Y=\Ind_{P/F}(\chi R)\). For every scalar \(\mu\), with ordinary centre \(C\) as in \eqref{calc:257b} and \(C=0\) at tame or unramified height,
\begin{equation}\label{eq:calculation-108}
\frac{w_F(Y\mu,\psi_F)}{w_F(\Pi\mu,\psi_F)}
=\Delta\!\left(N_{D/P}\!\left(\frac{\beta+C}{\gamma+C}\right)\right).
\end{equation}
\end{lemma}
\begin{proof}
In the split range \(m<u<2(m-2i)\) use the common field of Proposition~\ref{calc:255r}, the raw trace character \(\psi_P=\psi_F\circ\Tr_{P/F}\), and its conductor-one rescaling \(\psi_P^\circ(t)=\psi_P(st)\), \(v_Ps=-i\). Write \(V=\beta-\gamma=sg\), \(N=N_{D/P}\), \(\Delta=\chi_E/\chi\). The true relative reference has field label \(\xi=\lambda_D/(\chi_E\circ N)\) and coefficient \(g\) for \(\psi_P^\circ\); the true relative ordinary law shows that this is an allowed quadratic type over \(P\). Let \(d\) be the height of \(\mu\). Write \(S=\max(m,2d),\ k=\max(a,d+1),\ \eta=\chi(\mu\circ N_{P/F}),\ c_0=\gamma+C,\ Q=\beta+C=c_0+V\). Let \(c'\) denote a true raw midpoint of \(\eta\), \(Q'=c'+V\), \(H=c'-c_0\). Both \(c_0,c'\) have valuation \(-S\); \(v_P H\ge1-k-i\) by the midpoint argument of Proposition~\ref{calcs:E4.8}, using \(v_P(c-\gamma)\ge1-a-i\) for the reference inducing character. To recall the comparison, on \(U_P^k\) the norm of \(1+x\) is \(1+\Tr x+Nx\); the trace has order \(\ge\lfloor(k+i+1)/2\rfloor>d/2\) at positive \(d\), and the norm has order \(k>d\). Hence \(\mu\circ N_{P/F}\) is ordinary there with raw coefficient \(C\). Raw trace duality gives exactly the stated precision. Since \(v_DV=-u-2i>-2S\), both \(Q,Q'\) have \(D\)-order \(-2S\).

The upper quadratic scalar formula \eqref{calc:265b} is applicable to \(R\eta\) because \(\Sw_P\eta=S-i>u/2\). With \(B=c'/s\), the formula has determinant factor \(\xi(sB)^{-1}\), additive term \(\psi_P^\circ(\Tr_{D/P}g)\), remaining field evaluation \(\xi(1+g/B)^{-1}\), and character evaluation \(\eta(N(1+g/B))^{-1}\), times \(w_P(\eta,\psi_P)^2\). The occurrence of \(sB\) in the determinant is the raw additive rescaling. Induction gives
\begin{equation*}
\fitmath{.987\linewidth}{w_F(Y\mu)=w_F(T\mu)^2\,\xi(Q')^{-1}
       \psi_F(\Tr_{D/F}V)\,
       \eta(N(Q'/c'))^{-1}.}
\end{equation*}
The squared induction constant is already in \(w_F(T\mu)^2\). By signed local rank two, the square may be evaluated at the compact quadratic. For \(2d<m\) it is
\begin{equation*}
\fitmath{.987\linewidth}{\psi_F(2\Tr_{P/F}\gamma+4C)\,
   \chi_E(c_0)^{-2}\mu(N_{P/F}c_0)^{-2}.}
\end{equation*}
For \(2d>m\) replace its additive term by \(\psi_F(2\Tr_{P/F}\gamma)\) and its ground character term by \(\mu((N_{P/F}c_0)/C^2)^{-2}w_F(\mu)^4\). The analogous terms of \eqref{calc:257b} cancel in either case, using \(\Tr_{D/F}\gamma=2\Tr_{P/F}\gamma\) and \(\lambda_D=\xi(\chi_E\circ N)\). Dividing by the proposed right side of \eqref{eq:calculation-108} leaves
\begin{equation*}
\fitmath{.987\linewidth}{\xi(Q/Q')\,\eta(N(1+z)),\qquad
      z=HV/(c_0Q'),\qquad
      1+z=(Q/c_0)/(Q'/c').}
\end{equation*}
Its value is one. The increment of \(Q/Q'=1-H/Q'\) has order \(\ge2(S+1-k-i)\ge m+1-2i\ge j\) in \(D\), so \(\xi\) reads \(\psi_P(\Tr_{D/P}(-VH/Q'))\). Also
\(v_D z\ge 2(1-k-i)-u-2i+4S>S .\)
For \(d<a\) the excess over \(S\) is at least \(1+\delta-4i\); for \(d\ge a\) it is at least \(4d-u-4i\ge2+\delta-4i\). Thus \(\Tr_{D/P}z\) is in the ordinary range of \(\eta\), while \(c'Nz\) has positive order. This makes the second factor \(\psi_P(\Tr_{D/P}(c'z))\). The residual trace argument is \(H^2V/(c_0Q')\), of \(D\)-order at least \(4(1-k-i)-u-2i+4S\ge\delta+2-6i\ge2-2i\). Its trace has \(P\)-order at least \(1-i\), the conductor ideal exponent of \(\psi_P\). This proves \eqref{eq:calculation-108}.
\end{proof}

\subsection{Residual signs and the recursive character}

\begin{lemma}[Residual signs at the largest excess]\label{calcs:E4.14}\label{calc:255x}
At \(u=2m-1\), \(m\ge3\), all field-label deformations remaining after the scalar signs and one minimizing sign are trivial on \(U_D^2\). Their number is \(|k_F|/2^d\), where
\[
d=\dim_{\mathbf F_2}\left\langle\overline{-\varpi/N_{E/F}(z)},\overline{B_1/A_1}\right\rangle.
\]
A basis of the residual quotient gives a minimal set of further sign probes. This separation does not establish arithmetic existence with the required signed values.
\end{lemma}
\begin{proof}
At \(u=2m-1\) one has \(\delta=1,\ j=m\ge3\).
Fix the quartic coefficient, recursive data and central character
as in Proposition~\ref{calc:255l}. Apply Lemma~\ref{calc:255t}
with \(r=j\). By \eqref{eq:calculation-105} the scalar arguments
generate \(U_D^2\) modulo \(U_D^j\). Thus every remaining
deformation kills \(U_D^2\), and Lemma~\ref{calc:255k} gives
the stated count.
More explicitly, after killing \(b,y\) the quotient is the first residue grade in the uniformizer \(y\), modulo the two displayed vectors. Lifting a residue basis of that quotient to the probes of Proposition~\ref{calcs:E4.2} detects every remaining deformation; its dimension is the minimal number of sign probes for that purpose since each gives one binary character value. If \(k_F=\mathbf F_2\) the first vector is nonzero, and already the scalar family and the original mark determine the entire residual label. This is a uniqueness assertion for a fixed coefficient and recursion.

At the same endpoint the criterion for an equal-depth quadratic test to minimize has an elementary description: its quadratic uniformizer polynomial \(g=X^2-T'X+N'\), with the normalization of \eqref{calc:247a}, Lemma~\ref{calc:255q}, must satisfy \(\overline{N'/\varpi}=\overline{N_{E/F}(z)/\varpi}\). Indeed the threshold of Lemma~\ref{calcs:E4.7} is \(v_Eg(z)\ge3\), and
\(g(z)=(\Tr_{E/F}z-T')z+N'-N_{E/F}(z)\). The first term already has order at least three. Conversely a test attaining the minimum admits a maximizing presentation by Lemma~\ref{calcs:E4.7}. In particular over \(k_F=\mathbf F_2\) every quadratic test of Swan \(m\) is minimizing: its uniformizer norm is necessarily \(\varpi\) times a unit of residue one. This conclusion holds for all odd \(m>1\), including primitive tests when they exist.

In this residue field choose any nontrivial first-unit quadratic character \(\kappa\) on \(F^\times\) of break one. It exists by extending the nontrivial character of \(U_F^1/U_F^2\) trivially over a chosen uniformizer, as the residue units are trivial. Its companion \(\kappa\zeta\), with \(\zeta\) unramified quadratic, also has break one. Write \(P,P'\) for their ramified quadratic fields. Both supply genuine minimizing Weil tests: on either field take a character of height \(m-1\), nontrivial on its last grade. It differs from its conjugate on \(1+w^{m-2}\) for a uniformizer \(w\): the conjugation quotient has nonzero leading term in grade \(m-1\) since the break is one, \(m-2\) is odd, and the residue field has order two. Its quadratic induction is therefore irreducible and has Swan \(m\) by the induction conductor formula. The local rank-two correspondence, \eqref{calc:248a} and \eqref{calc:249a} give the same minimizing property for an arithmetic candidate marked at the first of these tests.

Here \(u>2(m-2)\), so the two arithmetic extensions at \(P\) in \eqref{calc:253c} differ by \(\kappa\). They have identical root at the first test and opposite roots at the second: a test induced from \(P'\) is fixed by \(\kappa\zeta\), so a source twist by \(\kappa\) multiplies the pair root by the unramified sign, which is minus one at the odd pair Swan \(2m+u\). The same compact statement follows by twisting the source and transferring to its quadratic test. One test from \(P'\) therefore distinguishes the relative extension sign uniformly, including \(m=3\). Neither this separation nor the trivial residual-label ambiguity constructs an arithmetic table with the required signed values.
\end{proof}

\begin{proposition}[Minimizing inducing fields and their counts]\label{calcs:E4.16}\label{calc:255z}
Suppose \(m>8e_F\), where \(e_F=v_F(2)\), and \(m\le u<2m\) in the dyadic row. Let \(E\) be the compact field of a minimizing mark, \(l\) its quadratic break, \(b_0=(2m-u+1)/2\), and \(\kappa_P\) the character of a quadratic field \(P\). If $b_0>2l$, the only genuine inducing field of a minimizing
rank-two test is $E$.
If $l<b_0\le2l$, the inducing fields are $E$ and all ramified
quadratic fields $P\ne E$ of break $l$ satisfying
$\Sw(\kappa_P\kappa_E)\le2l-b_0$.
If $b_0\le l$, they are all ramified quadratic fields $P/F$
whose break $l_P$ satisfies $l_P\ge b_0$.
If $b_0>2l$, put \(H=(u-1)/2\); the number of minimizing tests up to unramified twist is \((q-1)q^H\). In either remaining case, each listed field contributes exactly \((q-1)q^{H_P}/2\) minimizing tests up to unramified twist, where \(q=|k_F|\) and
\begin{equation*}
\fitmath{.987\linewidth}{H_P=\left\lfloor(2(m-2l_P)+u)/4\right\rfloor .}
\end{equation*}
The contributions from different fields are disjoint.
\end{proposition}
\begin{proof}
To prove this, any ramified quadratic has break \(\le2e_F\) by the different of its Eisenstein uniformizer polynomial. Thus \(m>4l_P\) for each such field. By the alignment in the proof of Lemma~\ref{calc:255q}, every minimizing test has a maximizing presentation, and each such presentation gives minimizing tests. Its field \(P\) gives a self-twist as there, since \(\lceil a/2\rceil>l_P\) for \(a=(m+1)/2\), hence is an inducing field. Uniqueness is checked below. The test of Lemma~\ref{calcs:E4.7} for \(P\ne E\) is \(l+l_P-c\ge b_0\), with \(c=\Sw(\kappa_P\kappa_E)\). At unequal breaks its left side is \(\min(l,l_P)\); at equal breaks it runs between \(l\) and \(2l\), inclusive of the unramified companion. This gives the three cases. No test of different depth can minimize by \eqref{calc:248a} and the different-depth quadratic Swan.

For any listed \(P\) fix one minimizing \(\Ind_{P/F}\theta\). The orientation is immaterial in the last two cases. Write \(L_P=m-2l_P\). If $b_0>2l$, then \(2m-u>4l\), hence \(u<2L_E\) and the ball \(\Ind(\theta\alpha)\), \(\Sw\alpha\le H<L_E\), is exactly the minimizing set by the two-height calculation in the proof of Lemma~\ref{calc:255q}. The conjugate ball is disjoint before induction and gives the same representations. In the other two cases \(2m-u=2b_0-1<4l_P\), so \(u>2L_P\). The same calculation gives precisely \(\theta\alpha\) with \(\Sw_P\alpha\le H_P\) over this field. Here \(H_P=m-l_P-\lceil(2m-u)/4\rceil<m-l_P\), whereas \(H_P\ge L_P\). These perturbations preserve the height \(m-l_P\) of \(\theta\), and their conjugate ratios have height \(<L_P\) because conjugation gains \(l_P\) on increments. The conjugate ratio of \(\theta\alpha\) therefore retains the positive height \(L_P\).

Every unramified character of \(P\) comes from \(F\), since its residue degree over \(F\) is one. This leaves \((q-1)q^J\) distinct unit characters in a ball of height \(J\). If $b_0>2l$, only the near orientation occurs inside the chosen ball. In the other two cases the ball contains both orientations, and the two restrictions to units differ by the just-computed positive conjugate height. This gives the factor of two. Finally if the test from \(P\) also admitted induction from \(P'\ne P\), twisting by \(\kappa_{P'}\) would fix it. On \(W_P\), the pulled-back quadratic character is nontrivial and must exchange the two inducing characters. Their ratio has height \(m-2l_P>4e_F\), whereas every quadratic character of \(P\) has height at most \(2v_P(2)=4e_F\). This proves disjointness, including after unramified twist. These descriptions and counts determine the arithmetic tests to compare; they do not establish their equality with compact signed factors.
\end{proof}

\begin{lemma}[The recursive character in the embedded field]\label{calcs:E4.17}\label{calc:255aa}
In the embedded split range \(m<u<2(m-2i)\), the full recursive subgroup and type group are
\[
H^j=(1+\mathfrak B^j)(1+\frP^{m+1}),\qquad
J=D^\times(1+\mathfrak B^j)(1+\frP^m).
\]
For \(X\in\mathfrak B^j\), the simple character is
\begin{equation}\label{eq:calculation-109}
\fitmath{.86\linewidth}{\Theta(1+X)=\chi_E(\det_P(1+X))\,
                 \psi_F\tr_F((\beta-\gamma)X).}
\end{equation}
Under the allowed changes of mark and label described below, the same quartic type has relative parameter \(R\lambda\alpha^{-1}\).
\end{lemma}
\begin{proof}
Continue in the split range \(m<u<2L_0,\ L_0=m-2i,\ \delta=2m-u>4i\) of Proposition~\ref{calc:255r}, Lemma~\ref{calc:255s}. Write \(h=(u-1)/2,\ j=h+1,\ a=(m+1)/2,\ k=\lceil j/2\rceil=\lfloor u/4\rfloor+1\), and \(\frP\) for the period-four radical. We now use the field \(P\subset D\), and write
\(\mathfrak B^n=\frP^n\cap\End_P(D)\).
In \eqref{eq:calculation-109}, \(\gamma=\varpi^{-a}z\)
acts by field multiplication. This extends Lemma~\ref{calcs:E4.9} to the full recursive matrix group.

Indeed use \(I:L\to D\) of Lemma~\ref{calcs:E4.9} and \(U=\ell I^{-1}=1+Z\) with \(Z\in\frP^{d_0}\), \(d_0=\delta-2i\). The auxiliary \(P\)-action of \eqref{calc:254a} is \(U\gamma U^{-1}\) on the generator, so \(X'=UXU^{-1}\) is auxiliary-linear and \(X'-X\in\frP^{j+d_0}\subset\frP^{m+1}\) since \(j+d_0=m+(\delta+1)/2-2i\ge m+1\). The same applies to \(U^{-1}\), proving the group assertions from \eqref{calc:255a}, \eqref{calc:257a}. Evaluate \(1+X\) as \((1+X)(1+X')^{-1}\) times \(1+X'\). The first factor has the ordinary trace law, and the second the auxiliary recursion. Conjugating the determinant and the trace containing \(U\gamma U^{-1}\) back to the genuine \(P\)-action leaves only the following extra additive argument beyond \eqref{eq:calculation-109}:
\begin{equation*}
\fitmath{.987\linewidth}{\tr_F\big(\beta(X'-X)X'(1+X')^{-1}\big).}
\end{equation*}
Replace \(\beta\) by \(\gamma\), \(X'-X\) by \([Z,X]\), and \(X'(1+X')^{-1}\) by \(X(1+X)^{-1}\). Indeed \(v_D(\beta-\gamma)=-2m+d_0\), the commutator error has order at least \(j+2d_0\), and the last difference has order at least \(j+d_0\). Each resulting trace error comes from order at least
\(-2m+2j+2d_0=\delta+1-4i>0\), hence is killed by \(\psi_F\). The remaining trace vanishes by cyclicity, since \(\gamma\) and \(X(1+X)^{-1}\) both commute with \(X\). This proves \eqref{eq:calculation-109}.

Let \(\lambda\) be any character of \(P^\times\) of height \(c\le h\). Choose an ordinary midpoint \(w\) at \(\psi_P^\circ=\psi_F\Tr_{P/F}(s\,\cdot)\), with \(v_Ps=-i\) as in Lemma~\ref{calcs:E4.9}, taking \(w=0\) at height zero. Let \(\alpha\) be any character trivial on \(U_P^k\). Put
\begin{equation*}
\fitmath{.987\linewidth}{p=sw,\quad \gamma_\lambda=\gamma-p,\quad z_\lambda=\varpi^a\gamma_\lambda,
 \qquad \chi_{E,\lambda}=\chi_E\lambda^{-1}\alpha .}
\end{equation*}
This gives an actual maximizing presentation of the same \(\Pi\), with the same oriented \(\lambda_D\). Indeed \(v_P(z_\lambda-z)\ge 2a-i-h=(\delta+3)/2-i>i+1\); the displacement in \(D\) has order strictly larger than \(v_D(b-z)=\delta+2-2i\). Thus \(z_\lambda\) is a uniformizer in \(P\) with \(v_D(b-z_\lambda)=\delta+2-2i\) and \(v_D(b-z_\lambda^\sigma)=2(i+1)\). Its polynomial is maximizing by \eqref{calc:247a}. The same construction \eqref{calc:254a} applies using \(y_\lambda=f_\lambda(b)/\varpi\), where \(f_\lambda\) is that uniformizer polynomial. Since \(a\ge k>c/2\), the new quadratic field label is ordinary on \(U_P^a\) at \(\gamma_\lambda\) for the raw trace additive character.

For \(X\in\mathfrak B^j\), the determinant increment is \(\tr_P X+\det_P X\), of respective term orders at least \(k\) and \(j>c\). Thus
\begin{equation*}
\fitmath{.987\linewidth}{\alpha(\det_P(1+X))=1,\qquad
 \lambda(\det_P(1+X))=\psi_F\tr_F(p X).}
\end{equation*}
The latter evaluation cancels the change from \(\beta-\gamma\) to \(\beta-\gamma_\lambda\) in \eqref{eq:calculation-109}. The calculation of \eqref{eq:calculation-109} applies also to the moved auxiliary basis since the same displacement bound \(d_0\) holds by Lemma~\ref{calcs:E4.9}. On \(1+\frP^{m+1}\) the coefficient is still \(\beta\). The character on \(U_D^1\) is kept fixed, so this is the same character on \(H^1=U_D^1 H^j\). One keeps the very same inducing representation \(\Lambda\) on \(J\), including its operators on \(1+\frP^m\). The two arrow spaces and trace correction in \eqref{calc:257a} use only the fixed chain with \(\OO_D\) at zero and the fixed \(\beta\). Therefore the odd line, its matrix-coefficient normalization and the field label \(\lambda_D\) coincide in these presentations. In particular \eqref{calc:262a} applies to the moved compact test. Its identification with the desired arithmetic quadratic is a separate rank-two question when \(c>a-i-1\).

In the relative quadratic field, the moved label is
\(\xi_\lambda=\xi((\lambda\alpha^{-1})\circ N_{D/P})\).
At the fixed additive normalization \(s\) the coefficient is \(g+w\), still of order \(-u\) because \(2c\le u-1\). The rank-two ordinary type really changes by the indicated determinant twist: on its period-two \(j\)-th radical the preceding trace-and-determinant calculation applies verbatim, and on \(D^\times\) it is the displayed field label. If the moved presentation uses \(s_\lambda=z_\lambda/f_\lambda'(z_\lambda)\), its coefficient is \((s/s_\lambda)(g+w)\), giving the identical raw trace law. Hence the new relative parameter is \(R\lambda\alpha^{-1}\) by local rank-two scalar compatibility.
\end{proof}

\section{Transport of the field label and uniqueness of the mark}\label{sec:group-E4.19}\runningguide{Part \thepart\quad\S\thesection\qquad Transport of the field label and uniqueness of the mark}

The field character is determined successively on the quotients
of the unit filtration. We compare two presentations at each
stage, then use the norm correction to prove uniqueness of the
split construction.

\subsection{Transport through the unit filtration}

\begin{lemma}[Filtered transport of full characters]\label{lem:filtered-character-transport}
Let \(K,K'\) be finite extensions of the same local field and
\(q:K\to K'\) a linear isometric bijection fixing \(1\), for their
normalized valuations. For an integer \(r\ge1\), if
\(q(x)q(y)/q(xy)\in U_{K'}^r\) for all nonzero \(x,y\), then
\(q\) induces an isomorphism
\(K^\times/U_K^r\simeq K'^\times/U_{K'}^r\).
It transports the full characters trivial on \(U_K^r\) by
composition with \(q^{-1}\), including their valuation values,
and fixes their restrictions
to scalar subfields fixed by \(q\).
If \(K/F\) is totally ramified of degree \(n\), a full character
is determined by its restrictions to \(U_K^1,F^\times\) and
its value at any element whose valuation is coprime to \(n\).
\end{lemma}

\begin{proof}
Linearity and isometry give
\(q(x(1+t))/q(x)=1+q(xt)/q(x)\in U_{K'}^r\) for \(vt\ge r\).
The product defect makes the resulting quotient map multiplicative.
Applying \(q^{-1}\) to the same defect gives its inverse.
For the last assertion, the quotient of two such characters
kills all units because the residue fields agree. It is therefore
unramified, and its value on a uniformizer has both \(n\)-th
power and the indicated coprime power equal to one.
\end{proof}
\begin{lemma}[Affine transport of the full test label]\label{calcs:E4.19}\label{calc:255ac}
Let \((P/F,\chi,\gamma,\chi_E)\) be oriented quadratic data with ramified inducing field of break \(i\), odd Swan \(m>4i\), and \(\Delta=\chi_E/\chi\). For a character \(\lambda\) of integral height \(0\le d<m-2i\), let \(S\) be its raw ordinary midpoint, zero at height zero, and put \(\gamma'=\gamma-S\), \(\chi'=\chi\lambda^{-1}\). The compact label is determined by
\begin{equation}\label{eq:calculation-110}
\fitmath{.86\linewidth}{\Delta'(A+B\gamma')=\Delta(A+B\gamma),
 \qquad \chi_E'=\chi'\Delta',\qquad (A,B)\ne(0,0).}
\end{equation}
Moreover \(\chi_E'/(\chi_E\lambda^{-1})\) is trivial on \(F^\times U_P^{i+1}\).
\end{lemma}
\begin{proof}
We use the oriented datum of \eqref{calc:259d}, with \(T=\Ind_{P/F}\chi\), \(m=2a-1\), and \(v_P\gamma=-m\). Put \(L_0=m-2i\) and \(\psi_P=\psi_F\Tr_{P/F}\). Lemma~\ref{calc:255ad}, whose proof uses only this quadratic datum, gives \(\Delta|_{U_P^{2i+1}}=1\) and \(\Delta|_{F^\times}=\kappa_{P/F}\). For \(v=A+B\gamma\ne0\), define
\begin{equation}\label{eq:calculation-111}
\fitmath{.86\linewidth}{\Omega(v):=
 \frac{\chi_E'(v)}{\chi_E(v)\lambda(v)^{-1}}
 =\frac{\Delta'(v)}{\Delta(v)}
 =\Delta\!\left(\frac{v}{v-BS}\right),\qquad
 \Omega|_{F^\times U_P^{i+1}}=1.}
\end{equation}

Indeed \(v_P(S/\gamma)\ge m-d-i\ge i+1\).
The affine map \(J(A+B\gamma)=A+B\gamma'\) is therefore
a linear isometry, by the opposite valuation parities.
Its exact multiplication defect is
\[
 J(v)J(w)-J(vw)=BB'S(S-(\gamma-\gamma^\sigma)).
\]
Since \(v_P(\gamma-\gamma^\sigma)=-m+i\), its relative
order is at least \(m-d\ge2i+1\).
The lemma constructs \(\Delta'\) as a full character,
trivial on \(U_P^{2i+1}\).
For \(v\in U_P^{i+1}\), the term \(B\gamma\) has order
at least \(i+1\), so \(v/J(v)\in U_P^{2i+1}\).
Thus \(\Delta'=\Delta\) there. For arbitrary \(v\ne0\),
\(v/J(v)\in U_P^{i+1}\), and \eqref{eq:calculation-110} now gives \eqref{eq:calculation-111}.

On \(U_P^a\), \(\chi\) is ordinary at \(\gamma\) by \eqref{calc:259d},
\(\lambda\) is ordinary at \(S\), and \(\Delta'\) is trivial,
since \(a\ge2i+1\) and \(d\le2(a-i)-2\).
Thus \(\chi_E'\) defines an actual compact odd quadratic
type at \(\gamma'\), with the required central character.
The induction of \(\chi'\) is irreducible: its conjugate
ratio retains height \(L_0>d\).

To identify this type with that induction, let \(\mu\) be
a ground character of height \(b\), with ordinary midpoint
\(C\), taking \(C=0\) at tame or unramified height. Put
\[
 M=\max(m,2b)-i,\quad k=\max(a,b+1),\quad
 Q=\gamma+C,\quad Q'=\gamma'+C.
\]
The characters \(\chi(\mu\circ N_{P/F})\) and
\(\chi'(\mu\circ N_{P/F})\) both have height \(M\),
and \(v_PQ=v_PQ'=-M-i\), by the parity of \(m\) and
\(d<m-2i\). They are ordinary on \(U_P^k\) at \(Q,Q'\).
Here \(\psi_P\) has conductor ideal \(\pp_P^{1-i}\).
For the scalar pullback, the trace increment
has ground order at least
\(\lfloor(k+i+1)/2\rfloor>b/2\), and the norm term
has order \(k>b\). Averaging the two Tate shells over
\(U_P^k\) selects \(QU_P^{M+1-k}\) and
\(Q'U_P^{M+1-k}\).
Their common residual grade is \(a-i\) for \(b<a\),
and \(b-i\) for \(b\ge a\), hence at least
\(a-i>\!d/2\).
In coordinates \(Q(1+t),Q'(1+t)\), the residual quotient
is exactly \(\lambda(1+t)\psi_P(-St)=1\).
The arithmetic standard-root ratio is therefore
\[
 \psi_P(-S)\frac{\chi(Q)}{\chi'(Q')}\,
       (\mu\circ N_{P/F})(Q/Q').
\]
The compact formulas of \eqref{calc:258a}
give the same expression with \(\chi,\chi'\) replaced by
\(\chi_E,\chi_E'\). The lower additive factor and the
upper scalar reference cancel separately.
These expressions agree by \(\Delta'(Q')=\Delta(Q)\).
Parity of \(m\) gives the same scalar conductors, and the
Euler factors are trivial. The signed local rank-two
converse proves the actual identification in \eqref{eq:calculation-110}.
\end{proof}

\begin{lemma}[The quadratic quotient at an arbitrary presentation]\label{calcs:E4.20}\label{calc:255ad}
For the oriented quadratic presentation of \eqref{calc:259d} with \(m>4i\), let \(\Delta=\chi_E/\chi\). Then \(\Delta|_{F^\times}=\kappa_{P/F}\) and \(\Delta|_{U_P^{2i+1}}=1\). If \(c\) is the true raw midpoint specified below, then for \(C\in F\) with \(v_P(C/\gamma)>i\),
\[
\Delta(1+C/\gamma)=\psi_F\!\left(CN_{P/F}\!\left(\frac{c-\gamma}{\gamma+C}\right)\right).
\]
\end{lemma}
\begin{proof}
In Proposition~\ref{calc:255r}--Lemma~\ref{calc:255v} suppose \(m>4i\), write \(a=(m+1)/2\), and use the orientation of \(P=E\) in \eqref{calc:259d}. Put \(\Delta=\chi_E/\chi\), where \(\chi_E\) is the compact quadratic label at \(\gamma\) and \(\chi\) induces the rank-two parameter. Let \(c\) be a true raw midpoint of \(\chi\) on \(U_P^{a-\lfloor i/2\rfloor}\), with \(v_P(c-\gamma)\ge1-a-i\). Write \(N_0=N_{P/F}\). Then
\begin{equation}\label{eq:calculation-112}
\fitmath{.86\linewidth}{\Delta|_{F^\times}=\kappa_{P/F},\qquad
 \Delta|_{U_P^{2i+1}}=1,\qquad
 \Delta(1+C/\gamma)
    =\psi_F\!\left(C\,N_0\!\left(\frac{c-\gamma}{\gamma+C}\right)\right)
           \quad (C\in F,\ v_P(C/\gamma)>i).}
\end{equation}
In particular \(\Delta\) takes only sign values on \(U_P^{i+1}\) since squaring sends it into \(U_P^{2i+1}\) by \(v_P(2)\ge i\). The last term in \eqref{eq:calculation-112} is one for a common midpoint \(c=\gamma\); it also vanishes in the additive character as soon as \(v_P(C/\gamma)\ge2i+1\), at every presentation.

The first assertion is rank-two central compatibility and the induction determinant formula. For the evaluation, take \(d=-v_F C>0\), \(k=m-2d>i\), and choose a ground character \(\mu\) with ordinary coefficient \(C\) at height \(d\) by extending its ordinary law on \(U_F^{\lfloor d/2\rfloor+1}\). In the Tate variation of \(\chi\) by \(\mu_P=\mu\circ N_0\) use the raw additive character \(\psi_P=\psi_F\circ\Tr_{P/F}\) of conductor ideal \(\pp_P^{1-i}\). The height \(m-i\) of \(\chi\) has ordinary grade \(A=a-\lfloor i/2\rfloor\) and residual grade \(B=m-i+1-A=a-\lceil i/2\rceil\). The strict inequality \(2d<m-i\) gives \(B>d\), and \(B\le A\). For \(v_Px\ge B\), the trace has ground order at least \(\lfloor(B+i+1)/2\rfloor>d/2\), and the norm has ground order at least \(B>d\). Thus \(\mu_P(1+x)=\psi_P(Cx)\) on \(U_P^B\). In particular the two ordinary coefficients are \(c,c+C\), of the same order \(-m\). Summation over \(U_P^A\) in the Tate integrals restricts to \(cU_P^B,(c+C)U_P^B\) respectively; on writing the residual variables as \(1+x\), the added additive character cancels \(\mu_P(1+x)\) throughout. This gives
\begin{equation*}
\fitmath{.987\linewidth}{\frac{w_P(\chi\mu_P,\psi_P)}{w_P(\chi,\psi_P)}
 =\psi_F(2C)\chi(1+C/c)^{-1}\mu(N_0(c+C))^{-1}.}
\end{equation*}
The same quotient on the compact side by the lower quadratic standard formula \eqref{calc:287c} is
\(\psi_F(2C)\chi_E(1+C/\gamma)^{-1}\mu(N_0(\gamma+C))^{-1}\).
By the local rank-two theorem these are equal, since the induction constants cancel.

Set \(X=(c-\gamma)/(\gamma+C)\). The quotient of the two field arguments is
\((1+C/c)/(1+C/\gamma)=1-CX/c\), and \(v_P X\ge a-i\). Therefore
\(\Delta(1+C/\gamma)=\chi(1-CX/c)\,\mu(N_0(1+X)).\)
The first factor equals \(\psi_P(-CX)\) since \(v_P(CX/c)\ge k+a-i\ge a+1\). In the second, \(v_F\Tr X\ge\lfloor(a+1)/2\rfloor>d/2\) and \(v_F N_0X\ge a-i>d/2\) by \(a\ge2i+1\). Hence the second factor equals \(\psi_P(CX)\psi_F(CN_0X)\), proving \eqref{eq:calculation-112}. For integral \(C\), both labels are ordinary on \(1+C/\gamma\) and their quotient is one since \(v_P((c-\gamma)C/\gamma)\ge a-i>1-i\); the right side is also one. For \(k\ge2i+1\) and \(d>0\) one has \(d<a-i\), so the norm term is killed as claimed.

Finally, every member of \(U_P^{2i+1}\) can be written \(A_0(1+C/\gamma)\) with \(A_0\in U_F^{i+1}\) and \(v_P(C/\gamma)\ge2i+1\). This follows from the opposite valuation parities in the basis \(1,1/\gamma\), applied to the increment from one. Both factors are killed by the preceding identities. This proves the full unit restriction.
\end{proof}

\subsection{Moving the test and correcting the norm}

\begin{corollary}[Moving tests in the split range]\label{calcs:E4.21}\label{calc:255ae}
In \(m<u<2(m-2i)\), every moving character of height at most \((u-1)/2\) gives the compact test supplied by Lemma~\ref{calc:255ac}. Its shifted coefficient is still a maximizing mark for the same quartic, and the induced change of relative data preserves the oriented quartic field label \(\lambda_D\).
\end{corollary}
\begin{proof}
Keep \(a=(m+1)/2,\ L_0=m-2i,\ h=(u-1)/2,\ j=h+1\) and
\(\delta=2m-u>4i\). For every moving character of height
\(d\le h<L_0\), Lemma~\ref{calc:255ac} supplies the
compact test at \(\gamma'=\gamma-S\), with
\(\chi_E'=\chi\lambda^{-1}\Delta'\) and the full affine
value \eqref{eq:calculation-110}. Its quotient
\(\Omega=\chi_E'/(\chi_E\lambda^{-1})\) kills
\(F^\times U_P^{i+1}\).

The new coefficient is a maximizing mark for the same
quartic. In \(D\),
\[
 v_D(\beta-\gamma)=-u-2i,\qquad
 v_DS\ge-2h-2i>-u-2i,\qquad
 v_D(\beta-\gamma'^\sigma)=-2m+2i.
\]
Thus the polynomial of \(z'=\varpi^a\gamma'\), evaluated
at \(b\), has order \(\delta+4\), as required in
\eqref{calc:247a}.
Moreover \(k=\lceil j/2\rceil\ge i+1\), so \(\Omega\)
is trivial on the determinant increments of the recursive
group. We apply Lemma~\ref{calc:255aa} with
\(\alpha=\Omega\): the actual moved test gives the
same quartic type with the same oriented field label
\(\lambda_D\).
\end{proof}

\begin{proposition}[A norm correction for all minimizing signs]\label{calcs:E4.22}\label{calc:255af}
In \(m<u<2(m-2i)\), fix an induced minimizing mark and its true embedding \(P\subset D\). The norm-corrected field label specified below defines a two-sided inverse on the marked data. Its induced parameter has determinant \(\omega_\Pi\), matches every signed scalar standard and every individual signed minimizing factor, and has the same pair Swan at every rank-two test.
\end{proposition}
\begin{proof}
Let \(m<u<2(m-2i)\), with a minimizing mark induced from the ramified quadratic \(P/F\) of break \(i\). In particular \(\delta=2m-u>4i\). We apply Proposition~\ref{calc:255r}, Lemma~\ref{calc:255s}, with the true embedding \(P\subset D\) attached to the chosen mark and the auxiliary quadratic \(L/P\) of \eqref{calc:254a}. Denote their norms to \(P\) by \(N_D,N_L\). The ground-linear map \(\ell:L\longrightarrow D\) sends \(1,z,Y_0,zY_0\) to \(1,b,y,by\), where \(Y_0^2=A(z)+B(z)Y_0\), and \(z\) in \(D\) is the nearby true root of \(f\). Write \(\Delta=\chi_E/\chi\). For \(t\in D^\times\) put
\begin{equation}\label{eq:calculation-113}
\fitmath{.86\linewidth}{\theta(t)=\Delta\!\left(\frac{N_D(t)}{N_L(\ell^{-1}t)}\right),
 \qquad
   \xi_{\rm corr}(t)=\frac{\lambda_D(t)\theta(t)}{\chi_E(N_Dt)}
            =\frac{\lambda_D(t)}{\chi(N_Dt)\Delta(N_L(\ell^{-1}t))}.}
\end{equation}
We use \(\xi_{\rm corr}\) as the rank-two field label at \(g=(\beta-\gamma)/s\) over \(P\), with the normalization of Lemma~\ref{calcs:E4.9}. Write \(R_{\rm corr}\) for the corresponding rank-two parameter and
\(Y_{\rm corr}=\Ind_{P/F}(\chi R_{\rm corr}).\)
Then \(\det Y_{\rm corr}=\omega_\Pi\), every scalar standard agrees with its full sign, and the signed factors agree for every minimizing rank-two test. All pair Swans agree. There is a two-sided inverse on marked coefficients and their full field labels. This includes every split \(u=m+2\) (\(m>4i+2\)), with no lower bound on the different of \(D/P\) beyond its ramification. The result concerns the minimum locus for quadratic tests. Comparing nonminimizing tests and descending to unmarked classes still require proof.

\proofstep{1}{Transporting the norm character}\hypertarget{proofstep:6054747}{}  The product error of \(\ell\) has relative order at least \(\delta\) by \eqref{calc:255b}. Quadratic trace and norm bounds give
\(N_L(U_L^\delta)\subset U_P^{\lceil\delta/2\rceil}\subset U_P^{2i+1}\), killed by \(\Delta\) by Lemma~\ref{calc:255ad}. Lemma~\ref{lem:filtered-character-transport} therefore transports the full character \(\Delta\circ N_L\) along \(\ell\), proving that \(\theta\) in \eqref{eq:calculation-113} is a full character. It is trivial on \(F^\times\), where both norms are squares. The estimate for \(Q\) in Lemma~\ref{calcs:E4.9} gives \(\theta|_{U_D^j}=1\), \(j=(u+1)/2\), since the norm ratio there belongs to \(U_P^a\) and \(a=(m+1)/2\ge2i+2\). Thus \(\lambda_D\theta\) gives an allowed field extension with the very same recursive data. In particular Lemma~\ref{calcs:E4.9} proves the ordinary law, determinant and inverse for \eqref{eq:calculation-113}. On returning from a marked rank-two presentation use \(\lambda_D=\xi_{\rm corr}(\chi_E\circ N_D)\theta^{-1}\). The coefficient inverse in Lemma~\ref{calcs:E4.9} recovers both fields used in \eqref{eq:calculation-113} and hence the same \(\theta\).

\proofstep{2}{Uncorrected discrepancy}\hypertarget{proofstep:6055934}{}  We first apply the original rule Lemma~\ref{calcs:E4.9} to a general compact field label \(\lambda_D\), writing \(Y_{\rm ref}\) for its parameter. At a ground standard with ordinary midpoint \(C\), set \(t=\beta+C\). Lemma~\ref{calc:255v} gives the arithmetic root divided by the compact root as precisely \(\theta(t)\), since \(\ell^{-1}t=\gamma+C\) is in the auxiliary copy of \(P\).

Every minimizing quadratic parameter has the form \(T_\lambda=\Ind_{P/F}(\chi\lambda^{-1})\), with \(\Sw_P\lambda\le h=(u-1)/2\) by Proposition~\ref{calcs:E4.8}. We use the true moved mark of Corollary~\ref{calc:255ae}, writing \(\gamma'=\gamma-p,\ \chi'=\chi\lambda^{-1}\), and let \(Q'\) denote its compact quadratic label. For the affine isometry \(q(A_0+A_1\gamma')=A_0+A_1\gamma\) one has \(Q'=\chi'\Delta'\), \(\Delta'=\Delta\circ q\). Set
\begin{equation*}
\fitmath{.987\linewidth}{t=(\beta-\gamma')(\beta-\gamma'^\sigma),\qquad
       \phi=f_\beta(\gamma'),\quad
       n_1=N_D(\beta-\gamma'),\quad n_2=N_D(\beta-\gamma'^\sigma).}
\end{equation*}
Here \(f_\beta\) is the characteristic polynomial of \(\beta\) over \(F\), so \(N_Dt=n_1n_2,\ \phi=n_1 n_2^\sigma\).

To evaluate \(Y_{\rm ref}\) at this test use the provisional label \(Q_0=\chi_E\lambda^{-1}=\chi'\Delta\) at \(\gamma'\). By Lemma~\ref{calc:255aa} it is an allowed mark for the very same compact quartic. Its relative label gives \(R\lambda\), where \(R\) is the original uncorrected relative parameter, and \(\chi'(R\lambda)=\chi R\). The calculation in Lemma~\ref{calc:255u} uses the arithmetic induction and the compact marked formula separately. It applies with this provisional label since \((\gamma'-\gamma'^\sigma)\) is a true raw midpoint for \(\chi'/\chi'^\sigma\) by the raw ordinary law on \(U_P^a\) as in Proposition~\ref{calcs:E4.8}. Explicitly the low and high Mackey factors together have the field factor \((\lambda_D/(Q_0\circ N_D))(t)^{-1}\), the factor \((\chi'^\sigma/\chi')(n_2)\) and the additive factor \(\psi_F(2\Tr_{D/F}(\beta-\gamma'))\). The denominator \((\gamma'-\gamma'^\sigma)^2\) in the high norm is ground. The compact root by \eqref{calc:262a} is \(\lambda_D(t)^{-1} Q'(\phi)\) times the identical additive factor, by the cubic coefficient of the moved \eqref{calc:254a}. It follows that the arithmetic-to-compact ratio is exactly
\begin{equation}\label{eq:calculation-114}
\fitmath{.86\linewidth}{\frac{Q_0(n_1n_2)(\chi'^\sigma/\chi')(n_2)}{Q'(\phi)}
       =\Delta\!\left(\frac{N_Dt}{q(\phi)}\right).}
\end{equation}
In particular the value of the actual moved label on the odd argument has been retained.

Let \(f'=f+\varpi d\) denote the monic uniformizer polynomial of \(z'=\varpi^a\gamma'\), writing \(f'\) here for the moved polynomial. Then \(d\) is affine and \(v_Pd(z)\ge(\delta+1)/2\) by \eqref{calc:247a}, since both marks maximize. We apply Lemma~\ref{calc:255n} to divide
\(A-d(B+d)=c_d f'+A_d,\qquad c_d=-d_1(B_1+d_1).\)
The two arguments to compare are
\begin{equation*}
\fitmath{.987\linewidth}{\begin{aligned}
         q(\phi)&=-\varpi^{-2m}A_d(z),\\
         N_L(\ell^{-1}t)
            &=\varpi^{-2m} N_L(Y_0+d(z))\\
            &=\varpi^{-2m}\big(-A(z)+d(z)B(z)+d(z)^2\big).
 \end{aligned}}
\end{equation*}
Their difference is \(\varpi^{-2m}c_d\varpi d(z)\), since \(f'(z)=\varpi d(z)\). The second argument before multiplying by \(\varpi^{-2m}\) has \(P\)-order \(\delta\). The two slopes \(d_1,B_1\) have ground order at least \(\lceil(\delta-1)/4\rceil\); hence \(v_Pc_d\ge\delta-1\). The relative error consequently has order at least
\begin{equation*}
\fitmath{.987\linewidth}{(\delta-1)+2+(\delta+1)/2-\delta
                      =(\delta+3)/2>2i .}
\end{equation*}
It is invisible to \(\Delta\) by Lemma~\ref{calcs:E4.20}. Thus \eqref{eq:calculation-114} equals \(\theta(t)\) for every minimizing quadratic, with the absolute sign at the original mark included.

\proofstep{3}{Cancelling the compact and arithmetic discrepancy}\hypertarget{proofstep:6059892}{}  We apply both uncorrected computations to the quartic with field label \(\lambda_D\theta\). Its parameter by Lemma~\ref{calcs:E4.9} is \(Y_{\rm corr}\). The tests, quadratic labels, and all auxiliary data in \eqref{eq:calculation-114} are identical by Lemma~\ref{calcs:E4.17} and the triviality on \(U_D^j\). Its compact scalar or marked root, divided by the original compact root, is \(\theta(t)^{-1}\) by \eqref{calc:257b} or \eqref{calc:262a}, including the odd orientation of \eqref{calc:257a}. This cancels the computed discrepancy at every indicated argument. There is no further sign choice. Equations \eqref{calc:248a}, \eqref{calc:249a}, \eqref{calc:253b} give the common conductors, and the Euler factors are one for these irreducibles of unequal ranks. Determinants, additive-character change and unramified variation give the full local factors. The same calculations in the inverse direction apply at any chosen marked presentation as in Lemma~\ref{calcs:E4.9}.
\end{proof}

\begin{corollary}[The split prescription at the scalar Swan]\label{calcs:E4.23}\label{calc:255ag}
Let \(T=\Ind_{P/F}\chi\) be the mark and suppose \(u=m,\ m>4i\). Then \eqref{eq:calculation-113}, with the same two quadratic norms, gives the two-sided inverse on marked data, correct determinant, all scalar standards, all individual signed minimizing tests and all pair conductors. This includes \(m=4i+1\).
\end{corollary}
\begin{proof}
Here are the endpoint checks for the argument. One has \(\delta=m>4i,\ a=(m+1)/2\ge2i+1,\ h=a-1,\ j=a,\ L_0=m-2i\ge a,\ k=\lceil j/2\rceil\ge i+1\). The arithmetic mark is split by \eqref{calc:253b}, and all minimizing tests are \(T_\lambda=\Ind_{P/F}(\chi\lambda^{-1})\) for changes of height at most \(h<L_0\), by the two-height argument of Proposition~\ref{calc:255o}. Equation \eqref{calc:259d} identifies the true compact field at this level. The strict Hensel inequality in Proposition~\ref{calc:255r} remains \(\delta+4>4(i+1)\), the order of \(b-z\) remains \(\delta+2-2i\), and the inverse by Krasner in Lemma~\ref{calc:255s} applies with \(v_Dg=-m\). For \(d_0=\delta-2i\), the two estimates in Lemma~\ref{calcs:E4.9}, Lemma~\ref{calc:255aa} become \(j+d_0-m=a-2i\ge1\) and \(2j+2d_0-2m=m+1-4i>0\). They prove the same ordinary relative label and full recursive matrix character. The Heisenberg orientation is still the one in \eqref{calc:257a}; the even torus weights of Lemma~\ref{calc:255f} require no choice in this calculation.

The character bound Lemma~\ref{calc:255ad} allows \(a=2i+1\). For a moved test, \(m-h=a\ge2i+1\), \(v_P(S/\gamma)\ge a-i\ge i+1\), and the common residual Tate grade in Lemma~\ref{calc:255ac} is at least \(a-i>h/2\). Thus the affine transport remains multiplicative and the proof by signed rank-two converse gives the actual moved label, with \(\Delta'/\Delta\) trivial on \(U_P^{i+1}\). This suffices for the recursive determinant in Lemma~\ref{calcs:E4.17}; the full affine value in \eqref{eq:calculation-114} is needed at the polynomial argument. The raw ordinary midpoint of the conjugate ratio again follows by taking the conjugation quotient on \(U_P^{a-i}\), where its increment is of order at least \(a\). For Lemma~\ref{calc:255v} the estimate \(m+1-2i\ge j\) and the strict trace-error bound \(\delta+2-6i>2-2i\) persist. Finally the norm of the multiplicative error of \(\ell\) has grade at least \(\lceil\delta/2\rceil=a\ge2i+1\), the norm ratio for \(U_D^j\) lies in \(U_P^a\) by Lemma~\ref{calcs:E4.9}, and the moved polynomial error has grade at least \((\delta+3)/2>2i\). Hence the entire calculation Proposition~\ref{calcs:E4.22}, including correction of the absolute root at every mark, holds at \(u=m\). No different lower bound on the last quadratic step is involved.
\end{proof}

\subsection{Uniqueness on the two sides}

\begin{proposition}[Compact uniqueness at a fixed minimizing presentation]\label{calcs:E4.24}\label{calc:255ah}
Work throughout \(m\le u<2(m-2i)\), and fix a genuine minimizing rank-two presentation \((P,\gamma,\chi_E)\) as in Lemma~\ref{calc:255aa}, with \(P\subset D\). Write \(j=(u+1)/2,\ V=\beta-\gamma=sg\). In the actual \(P\)-linear realization write \(\mathfrak B^n=\frP^n\cap\End_P(D)\) for the period-two filtration. Two compact inputs giving the same arithmetic parameter by Proposition~\ref{calc:255af}, Corollary~\ref{calc:255ag} at this same presentation are isomorphic.
\end{proposition}
\begin{proof}
First, the relative parameter \(R_{\rm corr}\) is determined by the arithmetic quartic at the given orientation by \eqref{calc:253b}, since only one twisted summand has depth \(u/2<L_0\). By local rank two, the two ordinary relative presentations of this same representation can be put on a single \(P\)-chain with \(g_1-g_2\in\mathfrak B^{1-j}\). Indeed conjugate the truncated characters on \(1+\mathfrak B^j\) as in Lemma~\ref{calc:255q}, using equal odd degree-two strata at the same level. The conjugator normalizes the chain since it normalizes that radical power and hence its multiplier order. Trace duality at conductor one gives the displayed order. We may use a common normalization \(s\) by changing the coefficient inversely to the additive scaling. The scaled difference of the \(V\)'s has order at least \(1-j-2i\ge-m\), so the two \(\beta\)'s give the same ordinary trace law on \(1+\frP^{m+1}\). On \(1+\mathfrak B^j\) their characters agree by \eqref{eq:calculation-109}, since the varying phase is the conductor-one \(P\)-trace pairing with \(g_1-g_2\).

The two \(D^\times\)'s coincide modulo \(1+\mathfrak B^j\) as sets of cosets. In fact every nonzero \(a_0+a_1 g_1\), \(a_i\in P\), has order given by the smaller summand because \(u\) is odd. Replacing \(g_1\) by \(g_2\) changes its matrix relatively by order at least \(u+1-j=j\). The converse is identical. This also identifies the two principal-unit groups modulo that radical. Thus \(J,H^1,J^1\) coincide and the two extended types restrict to multiples of the same character on \(H^j=(1+\mathfrak B^j)(1+\frP^{m+1})\).

More generally, on such common groups equality on \(H^j\) suffices provided the central characters and all signed minimizing factors agree. The quotient of the two simple characters on \(H^1=U_D^1 H^j\) is trivial on \(H^j\). Its restriction to \(U_D^1\) kills \(U_D^j\) and ground principal units by central compatibility. Extend it to a character of \(D^\times\) trivial on \(F^\times U_D^j\) by finite abelian character extension, using the first coefficient field. It extends to \(J\) trivially on \(J\cap(1+\frP^j)\) as in Proposition~\ref{calc:255l}. After twisting by this character the restrictions to \(H^1\) agree. The Heisenberg representation on \(J^1\) is determined by its simple character. Schur's lemma then makes the remaining difference of the two extensions a character of \(J/J^1\), again trivial on ground scalars. Thus the original ratio is an allowed deformation of Proposition~\ref{calcs:E4.2} trivial on \(F^\times U_D^j\). Its signed separation argument uses only the maximizing probes, \eqref{calc:262a}, \(j\le m\) and odd \(\delta\); it applies also at \(u=m\). Equality of the signed factors forces this deformation to be trivial. In the present case these equalities and the central character follow from Proposition~\ref{calcs:E4.22}, Corollary~\ref{calcs:E4.23} at the common arithmetic parameter. Compact induction gives the assertion.
\end{proof}

\begin{proposition}[Separation of split arithmetic classes]\label{calcs:E4.25}\label{calc:255ai}
In the split case of \eqref{calc:253b} fix \(T=\Ind_{P/F}\chi\) and odd \(u=2h+1<2L\), where \(L=m-2i\). Take \(m\le u\), and put \(c=\lfloor h/2\rfloor,\ H=L-h\ge1\). For two candidates \(Y_j=\Ind_{P/F}(\chi R_j)\), \(j=1,2\), suppose their ground determinants agree and their individual signed roots agree at every
\begin{equation*}
\fitmath{.987\linewidth}{T_\lambda=\Ind_{P/F}(\chi\lambda^{-1}),
                          \qquad \Sw_P\lambda\le h.}
\end{equation*}
Then \(R_1\simeq R_2\), hence \(Y_1\simeq Y_2\). In particular the relative determinant over \(P\) need not be prescribed.
\end{proposition}
\begin{proof}
The proof recovers its missing trace information by polarizing the signed profile.

\proofstep{1}{The normalized profile}\hypertarget{proofstep:6068231}{}  Write \(v=v_P\), \(\psi^\circ(x)=\psi_F\Tr_{P/F}(sx)\) of conductor \(\pp_P\), \(v(s)=-i\). Put \(\eta=\chi/\chi^\sigma\) and take a true midpoint \(A\) of \(\eta\) for \(\psi^\circ\), of order \(-L\). Choose actual odd quadratic compact presentations \((K_j,g_j,\xi_j)\) of \(R_j\) over \(P\) at \(\psi^\circ\). Put
\begin{equation*}
\fitmath{.987\linewidth}{p_j=\Tr_{K_j/P}g_j,\quad n_j=N_{K_j/P}(g_j),
 \quad N_j(X)=X^2+p_jX+n_j,\quad D(X)=N_1(X)/N_2(X).}
\end{equation*}
Thus \(v(p_j)\ge-h,\ v(n_j)=-u\), and \(v_{K_j}g_j=-u\). All nonzero \(z\in\pp_P^{-h}\) can occur as coefficients of \(\lambda\) on \(U_P^{c+1}\), by extending that ordinary character. The same holds at zero. Write \(t=t_z=(sz)^\sigma/s\), so \(v(t)=v(z)\). Define
\begin{equation*}
\fitmath{.987\linewidth}{V_j(z)=(1+z/g_j)(1+t/(g_j+A)),\qquad
 B(z)=D(z)D(A+t)^\sigma .}
\end{equation*}
For every such pair \((\lambda,z)\) equality of the two signed responses, normalized at the reference \(T\), gives
\begin{equation}\label{eq:calculation-115}
\fitmath{.86\linewidth}{1=\frac{\xi_1(V_1(z))}{\xi_2(V_2(z))}
                 \lambda(B(z))\,\eta(D(A+t)/D(A)).}
\end{equation}
Indeed the Mackey factors are \(R_j\lambda\) and \(R_j\eta\lambda^\sigma\) after conjugating the upper term. Apply \eqref{calc:287c} to the lower factor and the upper calculation of \eqref{calc:258a}, \eqref{calc:265b} to the second. In the first calculation the specified coefficient on \(U_P^{c+1}\) suffices: the ordinary matrix group has grade \(h+1\), and its determinant increment has order at least \(\lceil(h+1)/2\rceil=c+1\), with the quadratic term of order \(\ge h+1\) killed by \(\lambda\). The upper midpoint is \(A+t\) since its ordinary group has grade \(\lfloor L/2\rfloor+1\ge c+1\). The varying field values after normalization are exactly the two factors of \(V_j\); the changes of additive character on the fixed determinants cancel separately upon normalization. The lower norm evaluation is \(\lambda(N_j(z))^{-1}\), up to common factors. The upper one is \((\eta\lambda^\sigma)(N_j(A+t)/(A+t)^2)^{-1}\), divided by the corresponding value at \(A\) for \(\eta\). All factors independent of \(j\) cancel. Taking reciprocals gives \eqref{eq:calculation-115}.

\proofstep{2}{Norm and preliminary trace digits}\hypertarget{proofstep:6070537}{}  Multiply \(\lambda\) by any character of height at most \(c\), keeping \(z\) fixed. Equation \eqref{eq:calculation-115} gives
\begin{equation}\label{eq:calculation-116}
\fitmath{.86\linewidth}{B(z)\in U_P^{c+1}\qquad(v(z)\ge-h).}
\end{equation}
Write \(b=v(n_1/n_2-1)\), \(f=h+v(p_1-p_2)\), both nonnegative with infinity allowed. Put \(q=p_1-p_2\), \(e=n_1-n_2\). As a function of \(X\) of positive order,
\begin{equation*}
\fitmath{.987\linewidth}{D(A+AX)-1
    =\frac{e+qA(1+X)}{A^2}
       \left((1+X)^2+\frac{p_2}{A}(1+X)+\frac{n_2}{A^2}\right)^{-1}.}
\end{equation*}
The last factor is a power series with integral coefficients and unit constant, since \(v(p_2/A)\ge H,\ v(n_2/A^2)=2H-1\). Hence the coefficients of the whole expression have order at least
\(J=\min(b+2H-1,f+H).\)
Since \(B(0)=(n_1/n_2)D(A)^\sigma\), \eqref{eq:calculation-116} forces \(b\ge\min(c+1,f+H)\). If \(f<c\), then \(b>f\), and for \(v(z)=-h\)
\begin{equation*}
\fitmath{.987\linewidth}{\frac{D(z)}{D(0)}-1=
 \frac{(p_1/n_1-p_2/n_2)z+(1/n_1-1/n_2)z^2}
      {1+p_2z/n_2+z^2/n_2}}
\end{equation*}
has order exactly \(f+1\) by the first numerator term. The upper quotient \(D(A+t)/D(A)-1\) has order at least \(J+H\ge f+2\). This contradicts \eqref{eq:calculation-116} for \(B(z)/B(0)\). Thus \(f\ge c,\ b\ge c+1\). At even \(h=2c\) this already gives \(v(q)\ge-c\).

\proofstep{3}{The last trace digit at odd \(h\)}\hypertarget{proofstep:6071938}{}  Suppose \(h=2c+1\), so \(u=4c+3\), \(L=2c+1+H\), \(v(q)\ge-c-1\). Choose \(z,y\) of orders \(-h,-c-1\) respectively, take corresponding characters \(\lambda_z,\lambda_y\), and divide \eqref{eq:calculation-115} for \((\lambda_z\lambda_y,z+y)\) by the product for the two separate arguments. Write \(t=t_z,\ r=t_y\). Here \(J\ge c+H\), \(v(t/A)=H\), \(v(r/A)=c+H\).

The high norm terms in this quotient are all one. Indeed the mixed multiplicative difference
\begin{equation*}
\fitmath{.987\linewidth}{\frac{D(A+t+r)D(A)}{D(A+t)D(A+r)}}
\end{equation*}
differs from one by order at least \(J+H+(c+H)\ge2c+3H>L\), using the above integral power series: mixed terms contain both \(t/A\) and \(r/A\). The single differences in the \(\lambda_z^\sigma,\lambda_y^\sigma\) terms have orders at least \(J+c+H>h,\ J+H>c+1\), respectively, while these characters have heights \(h,c+1\).

For the low norm terms, \(D(x)-1=(e+qx)/N_2(x)\) for \(x=z,y,z+y\) has order at least \(c+1\). In the first of the following quotients the denominator \(N_2(z)\) changes relatively by order at least \(c+1\) on adding \(y\), and in the second \(N_2(y)\) changes by order at least one on adding \(z\). Thus
\begin{equation*}
\fitmath{.987\linewidth}{\frac{D(z+y)}{D(z)}-1\equiv qy/n_2\pmod{\pp_P^{h+1}},
 \qquad
 \frac{D(z+y)}{D(y)}-1\equiv qz/n_2\pmod{\pp_P^{c+2}} .}
\end{equation*}
Here \(v(qy/n_2)\ge h,\ v(qz/n_2)\ge c+1\), so replacing the leading denominator by \(n_2\) was legitimate. Applying the two ordinary characters gives \(\psi^\circ(2zyq/n_2)=1\), since \(v(zyq/n_2)\ge0\) and the field is dyadic.

It remains to evaluate the field characters, with their signs. The low polar argument in \(K_j\) and the high one are respectively
\begin{equation*}
\fitmath{.987\linewidth}{\frac{(g_j+z+y)g_j}{(g_j+z)(g_j+y)}
     =1-\frac{zy}{(g_j+z)(g_j+y)},\quad
  1-\frac{tr}{(g_j+A+t)(g_j+A+r)} .}
\end{equation*}
Their increment grades are \(h+1\) and \(2(c+2H)\ge h+1\). Both characters are therefore ordinary at \(g_j\). Define
\begin{equation*}
\fitmath{.987\linewidth}{F_j(X,Y)=\Tr_{K_j/P}
         \frac{g_j}{(g_j+X)(g_j+Y)}
       =\frac{p_j n_j+2n_j(X+Y)+p_j XY}{N_j(X)N_j(Y)} .}
\end{equation*}
We claim
\begin{equation}\label{eq:calculation-117}
\fitmath{.86\linewidth}{F_1(z,y)-F_2(z,y)\equiv q/n_2\pmod{\pp_P^{u-c}},
 \qquad
 v(F_1(A+t,A+r)-F_2(A+t,A+r))\ge 2L-c-1.}
\end{equation}
For the first, divide both denominator factors by \(n_j\). The resulting units are one modulo \(\pp_P\) and agree across \(j\) modulo \(\pp_P^{c+1}\) by \(b\ge c+1,\ v(q)\ge-c-1\). The remaining numerator is \(n_j^{-1}(p_j+2(z+y)+p_jzy/n_j)\), with \(v(zy/n_j)=c+1\). All errors inside the parentheses from the latter term, the change of the normalized denominators, or changing the common prefactor to \(1/n_2\), have order at least \(-h+c+1=-c\). The leading difference \(q\) can be multiplied by a unit congruent to one modulo \(\pp_P\) at this precision. For the second put \(X=A+t,\ Y=A+r\), of orders \(-L\). After dividing \(N_j(X),N_j(Y)\) by \(X^2,Y^2\), the denominator units agree to grade \(\ge c+H\). The new numerator is
\begin{equation*}
\fitmath{.987\linewidth}{(XY)^{-1}\left(p_j(1+n_j/(XY))+2n_j(1/X+1/Y)\right).}
\end{equation*}
The parentheses have order at least \(-h\), since \(v(n_j/X)=-h+H-1\); their difference has order at least \(-c-1\) by \(v(q)\ge-c-1,\ b\ge c+1\). This proves \eqref{eq:calculation-117}.

Consequently the remaining polar identity is exactly \(\psi^\circ(-zyq/n_2)=1\): the low error has order at least \(u-c-3c-2=1\), and the upper term has order at least \(2L-c-1-3c-2=2H-1>0\). The leading residues of \(z,y\) may vary independently. Nondegeneracy of the additive residue pairing excludes \(v(q)=-c-1\). This proves \(v(p_1-p_2)\ge-c\) also at odd \(h\).

\proofstep{4}{Recovery of the whole relative label}\hypertarget{proofstep:6075823}{}  The norm and trace bounds are precisely those of the companion argument after \eqref{calc:287b}, applied at Swan \(u\), hence both quadratic classes admit the same coefficient \(g\) in the same field \(K\). More explicitly multiply the coefficients by a ground \(P\)-uniformizer to power \(h+1\). The companion polynomials of these uniformizers have trace differences of quadratic order at least \(2(h+1-c)\ge h+2\), and constant differences of quadratic order at least \(2(c+2)\ge h+3\). The companion matrices thus differ by order at least \(h+2\), which for the original coefficients is order at least \(-h\), the trace annihilator of the radical of grade \(h+1\). Their ordinary characters agree, so their extensions can be written on the same odd quadratic type group by simple-character intertwining as in \eqref{calc:293a}. For \(\vartheta=\xi_1/\xi_2\) in this presentation, \(\vartheta|_{U_K^{h+1}}=1\). Ground determinant equality gives \(\vartheta|_{F^\times}=1\) by the induction determinant and local rank two. Equation \eqref{eq:calculation-115} now gives
\begin{equation*}
\fitmath{.987\linewidth}{\vartheta\big((1+z/g)(1+t_z/(g+A))\big)=1
                            \qquad(v(z)\ge-h).}
\end{equation*}
The displayed units generate every principal unit modulo \(U_K^{h+1}\). Indeed \(z/g\) realizes each odd grade \(k\ge1\) through \(h\), with arbitrary leading residue. The second increment is always higher by \(2L-u>0\). At an even grade \(k\ge2\) take \(z/g,y/g\) of orders \(1,k-1\). The product of the displayed units for \(z,y\) divided by that for \(z+y\) has leading increment \(zy/g^2\): the first factor gives the exact increment \((zy/g^2)/(1+(z+y)/g)\), and the second factor contributes only at the strictly higher grade \(k+2(2L-u)\), by additivity of \(t_z\). Thus every nonzero leading even digit is available as well. Induction on grades proves generation. In the absolute root at \(T\), the two field arguments give \(\vartheta(s^2g(g+A))=1\) including raw additive scaling as in Proposition~\ref{calc:255r}. Its valuation is \(-u-2L-4i=-u-2m\), odd and hence coprime to \([K:F]=4\). The principal-unit equality, ground restriction and this value give \(\vartheta=1\) by Lemma~\ref{lem:filtered-character-transport}.
\end{proof}

\begin{proposition}[Independence of the split minimizing presentation]\label{calcs:E4.26}\label{calc:255aj}
In \(m\le u<2(m-2i)\), Proposition~\ref{calc:255af}, Corollary~\ref{calc:255ag} give a bijection on isomorphism classes at a fixed minimizing test. The bijection is independent of the minimizing test chosen. It preserves the determinant, scalar standards, every signed minimizing test and the pair conductors. Signed factors at nonminimizing tests are a separate issue.
\end{proposition}
\begin{proof}
The proof below uses Proposition~\ref{calc:255ai} for arithmetic uniqueness and compares the compact recursive characters under the presentation change.

\proofstep{1}{Uniqueness of the arithmetic class}\hypertarget{proofstep:6078819}{}  If a compact source gives two arithmetic classes, their determinants, minimum and whole set of minimizing tests agree by \eqref{calc:248a}, \eqref{calc:249a}, Proposition~\ref{calcs:E4.22}, Corollary~\ref{calcs:E4.23}. Choose one of its split minimizing tests \(T\). The two resulting arithmetic classes are in \eqref{calc:253b} at \(T\), with the same signed values on the entire ball of Proposition~\ref{calc:255r}. Thus Proposition~\ref{calcs:E4.25} applies. Every minimizing test in this ball is induced from the same \(P\); its near inducing character has conjugate ratio still of height \(L_0\). Its least inducing break is \(i\): the two-dimensional restriction shows that any other quadratic inducing field would have to give a quadratic character on \(P\) of height \(L_0\), whereas a field of break \(\le i\) gives height \(\le i<L_0\) on \(P\) by quadratic restriction. In particular the split inequality persists at every such mark.

\proofstep{2}{Reduction for compact uniqueness}\hypertarget{proofstep:6079813}{}  For two compact sources giving the same arithmetic class, choose the same minimizing test \(T\). One may use Lemma~\ref{calc:255aa}, Corollary~\ref{calc:255ae} to move from either original mark to \(T\), because the full minimizing set is the ball described above. These new presentations give the same arithmetic class by the preceding paragraph. Thus it suffices to compare two presentations \((P,\gamma_b,\chi_{E,b})\), \(b=1,2\), of the same quadratic compact test. Identify their two copies of \(P\) by \eqref{calc:259d}, with the orientation of the same \(\chi\), so
\(v_P(\gamma_1-\gamma_2)\ge1-a-i .\)
The arithmetic relative class is uniquely determined by the common quartic at \(T\). As in Proposition~\ref{calc:255ah} choose a common \(P\)-linear period-two chain on the two-dimensional \(P\)-space and align the relative ordinary coefficients at the same additive normalization, obtaining
\begin{equation*}
\fitmath{.987\linewidth}{\beta_b=\gamma_b+V_b,\qquad
  \ord V_b=-u-2i,\qquad
  V_1-V_2\in\mathfrak B^{1-j-2i}.}
\end{equation*}
Here \(\mathfrak B^r\) is the \(P\)-linear part of the period-four ground radical power \(\frP^r\). In particular the two relative fields agree as cosets modulo \(1+\mathfrak B^j\) by Proposition~\ref{calcs:E4.24}. Their groups \(J,H^1,J^1,H^j\) agree. The difference \(V_1-V_2\) is invisible on \(1+\frP^{m+1}\), and on \(1+\mathfrak B^j\) it pairs trivially by the conductor-one \(P\)-trace, exactly as in Proposition~\ref{calcs:E4.24}.

\proofstep{3}{The quadratic conjugator}\hypertarget{proofstep:6081381}{}  There is a period-two ground chain normalizer \(n\) on \(P\) carrying the first extended quadratic type to the second, so that the second character at \(x\) is the first at \(n^{-1}xn\). Indeed on \(1+\frP_2^a\) the two ordinary simple characters are conjugate as in \eqref{calc:259d}, with \(\frP_2\) the radical in \(\End_F(P)\). Their full intertwining groups are the odd extended type groups \(P^\times(1+\frP_2^a)\), and the extensions for a common representation agree after the conjugation: any further intertwiner of the extended characters already intertwines their common restriction, so lies in this group and fixes its character. Normalize \(n(1)=1\) by multiplying on the left by a field element. Then \(n\) preserves all lattices and \(nM_{\gamma_1}n^{-1}-M_{\gamma_2}\in\frP_2^{1-a}\). Applying this to \(1\) gives \(v_P(n(\gamma_1)-\gamma_1)\ge1-a-i\). As an \(F\)-linear map fixing \(1\),
\begin{equation*}
\fitmath{.987\linewidth}{n-1=C(\sigma-1),\qquad
 v_PC\ge a-2i,\qquad n-1\in\frP_2^{a-i}.}
\end{equation*}
The bound follows by dividing by \(\gamma_1^\sigma-\gamma_1\), of order \(-m+i\), and using the gain \(i\) under conjugation on \(P\).

Choose a \(P\)-basis of the relative space with weights \(0,1\) and let \(N\) act by \(n\) on both coordinates. Write \(L=N-1,\ d=2(a-i)=m+1-2i\). Then \(L\in\frP^d,\ d\ge j,\ 2d\ge m+1\). For \(X\in\mathfrak B^b\), the commutator \([X,L]\) agrees with a \(P\)-linear matrix in \(\mathfrak B^{b+d}\) modulo \(\frP^{b+m+1}\). Indeed on an entry \(M_x\) the commutator is \(-C(\sigma x-x)\sigma\), and replacing its final \(\sigma\) by \(1\) gains \(i\) in \(P\)-orders, or \(2i\) in the relative chain. The same congruence holds for \(N^{-1}XN-X\) and its reverse conjugation, since the terms with two \(L\)'s have order at least \(b+2d\). Applied to a nonzero multiplication matrix of field order \(b\) and then divided by it, the discrepancy belongs multiplicatively to \((1+\mathfrak B^j)(1+\frP^{m+1})\). Thus \(N\) normalizes the common groups above. For \(X\in\mathfrak B^j\) the additive discrepancy already has order at least \(j+d\ge m+1\).

\proofstep{4}{Matching the conjugated type characters}\hypertarget{proofstep:6083602}{}  Conjugate the first type by \(N\). On \(1+\frP^{m+1}\) its character equals the second one: the quadratic coefficient difference after conjugation has order \(\ge2(1-a)=1-m\), and the change to \(V_1\) has order at least \(-u-2i+d\ge1-m\). For \(X\in\mathfrak B^j\) write
\(E_X=(N^{-1}XN-X)(1+X)^{-1}\in\frP^{m+1}.\)
The extra phase in the first character on conjugating \(1+X\) is \(\psi_F(\tr_F(\beta_1 E_X))\). Its \(V_1\) term is trivial. Indeed the \(P\)-linear part has order at least \(j+d-u-2i=d-j+1-2i\ge1-2i\), so its \(P\)-trace belongs to \(\pp_P^{1-i}\), killed by the raw trace character. The remainder has order at least \(j+m+1-u-2i\ge1\).

For the term with \(\gamma_1\), write \(N^{-1}XN-X=[X,L]+R(X)\), with \(R\) additive and raising orders by \(2d\) or more. The trace against \(\gamma_1\) of \([X,L](1+X)^{-1}\) vanishes by cyclicity. The inverse may be removed from the \(R(X)\) term since \(-2m+2j+2d>0\). Taking the sum of the two diagonal block traces, the phase is therefore the one from
\begin{equation*}
\fitmath{.987\linewidth}{\tr_{\End_F(P)}
     \left(M_{\gamma_1}(n^{-1}M_t n-M_t)\right),
                    \qquad t=\tr_P X .}
\end{equation*}
The omitted first commutator on each diagonal block again has zero trace. One can replace \(t\) by \(t'=t+\det_P X\) and insert the multiplier \(M_{(1+t')^{-1}}\) on the right of the difference. In fact \(\det_P X\) has \(P\)-order at least \(j\) and \(t'\) has order at least \(\lceil j/2\rceil\). The first commutator still has zero trace against these commuting field multipliers; for \(R\) the respective errors have ground chain order at least \(-2m+2j+2d>0\) in the doubled grading. The increment
\((n^{-1}M_{t'}n-M_{t'})M_{(1+t')^{-1}}\) lies in \(\frP_2^a\) since its order is at least \(a-i+\lceil j/2\rceil\). The quadratic conjugacy therefore identifies this phase with
\begin{equation*}
\fitmath{.987\linewidth}{\chi_{E,2}(1+t')/\chi_{E,1}(1+t'),\qquad
                           1+t'=\det_P(1+X).}
\end{equation*}
By Lemma~\ref{calcs:E4.17} this is exactly the change in the recursive character. Thus the two extended types agree on \(H^j\) after conjugation. The last argument of Proposition~\ref{calcs:E4.24}, using the common central character and signed minimizing tests, proves the compact representations isomorphic.

Every arithmetic class at a given split mark has a compact realization by \eqref{calc:253b} and the marked inverse in Proposition~\ref{calcs:E4.22}, Corollary~\ref{calcs:E4.23}. Conversely every compact source with such a minimizing mark has the indicated construction: a defining-sequence mark first gives the minimizing ball by \eqref{calc:248a}. If the chosen split test is another member of this ball, view the ball from that test using \eqref{calc:249a} and the local quadratic conductor comparison. The defining-sequence mark is then itself induced from the same \(P\) by the two-height argument of Proposition~\ref{calc:255o}, and \eqref{calc:259d} applies. Thus the preceding two uniqueness proofs give the claimed class bijection and its independence of all the choices used here.
\end{proof}

\begin{lemma}[The embedded split mark at the boundary]\label{calcs:E4.27}
The embedded-field, full-label and uniqueness constructions of Propositions~\ref{calc:255r}--\ref{calc:255aj} remain valid throughout \(m\le u<2(m-2i)\), including \(u=m\). Their marked inverse and descent use the local quadratic comparison, compact type formulas and the two minimizing-locus separation statements. The scalar, duality and additive-character compatibilities can therefore be established from the signed minimizing comparisons alone.
\end{lemma}
\begin{proof}
Read Proposition~\ref{calc:255r}, Lemma~\ref{calc:255s}, Lemma~\ref{calc:255v}, Lemma~\ref{calc:255aa}, Lemma~\ref{calc:255ad}--Proposition~\ref{calc:255aj} with \(m\le u<2L_0,\ \delta=2m-u,\ h=(u-1)/2,\ j=h+1\). The field, label and uniqueness arguments require the local quadratic comparison, the compact type results \eqref{calc:247a}, \eqref{calc:254a}, \eqref{calc:255a}, \eqref{calc:257a}, \eqref{calc:262a}, the two minimizing-locus theorems and their separation statements. The earlier restricted discrepancy criteria are unnecessary.

\noindent\(\bullet\)\enspace The direct calculation at \eqref{calc:259d} gives the orientation. The two Hensel tests use \(a+2>2(i+1)\) over \(P\) and \(\delta+4>4(i+1)\) over \(D\). Conversely \(b=z+\varpi^a s g\) recovers \(z\) by the strict Krasner inequality and \(g\) by subtraction. At the polynomial error \(\delta+4\), affine changes have even order. No hypothesis on the last different enters. For \(d_0=\delta-2i\) one has
\begin{equation*}
\fitmath{.987\linewidth}{j+d_0-m=(\delta+1)/2-2i\ge1,\quad
 2j+d_0=2m+1-2i,\quad -2m+2j+2d_0=\delta+1-4i>0 .}
\end{equation*}
Thus the norm difference in Lemma~\ref{calcs:E4.9} and the trace error times the denominator increment both have order at least \(m+1-i\) for inputs of grade \(j\). The remaining trace difference, of order at least \(a\), is evaluated by the ordinary law. The same bounds justify the conjugation of the full matrix group in Lemma~\ref{calcs:E4.17}. Cyclicity kills the first commutator because \(X\) commutes with \(\gamma\) and \(X(1+X)^{-1}\), even though the basis change need not be \(P\)-linear.

\noindent\(\bullet\)\enspace In Lemma~\ref{calcs:E4.20}, for \(k=m-2d>i\) one has \(a-\lceil i/2\rceil>d\). In the residual Tate integral both the norm term and the trace error are therefore invisible. The correction \(\psi_F(CN_0 X)\) must be retained until \(k\ge2i+1\). In the application Corollary~\ref{calc:255ae} of Lemma~\ref{calc:255ac} one has \(m-h=(\delta+1)/2\ge2i+1\) and \(a-i>h/2\). Hence the affine map has product precision at least \(2i+1\), the quotient of discrepancies kills \(U_P^{i+1}\), and the midpoint change cancels on the whole common Tate lattice. Since \(\lceil j/2\rceil\ge i+1\), this is also enough for the actual recursion. At either scalar depth in Lemma~\ref{calcs:E4.12} the residual argument has order at least \(\delta+2-6i>2-2i\). Its trace vanishes for the raw character. At the moving mark, the induction factor has fourth power one by duality for \(\Ind1\), and the square of the conjugate-ratio root at the raw character is one by conjugation and duality. Thus the two factors at the ordinary and conjugate arguments leave the individual quotient \eqref{eq:calculation-114}. In its polynomial division the norm error has relative grade at least \((\delta+3)/2\). The norm of the product defect of \(\ell\) has grade at least \(\lceil\delta/2\rceil\), also \(>2i\). The character \(\theta\) is therefore multiplicative and trivial on \(U_D^j\), and the single correction in Proposition~\ref{calcs:E4.22} removes both discrepancies, including at the odd argument.

\noindent\(\bullet\)\enspace In Proposition~\ref{calc:255ai} the estimate on \(D(A+AX)-1\) uses all coefficients, since \(2H-1\ge1\). For \(f<c\), varying a maximal centre gives the unique least term of order \(f+1\), while the conjugate quotient starts at \(J+H\ge f+2\). When \(h=2c+1\), the two polar characters of heights \(h,c+1\) evaluated on the low norm differences give the doubled phase of order at least \(v_P2\). The low field trace instead has one copy of \(zyq/n_2\). The errors of \eqref{eq:calculation-117} have grades at least \(1\) and \(2H-1\) after multiplication. Thus nondegeneracy recovers the final trace digit even over the two-element field. After alignment, the even digits of the label are recovered by multiplying the odd probes and dividing by their sum probe. The valuation at the mark is \(-u-2m\), coprime to four. This checks absolute uniqueness. The same argument works for all \(0<u<2L_0\) in \eqref{calc:253b} when the stated minimizing profile is available. For \(h=0\) the trace estimate is automatic, the norm leading digit follows from \eqref{eq:calculation-116}, and the odd valuation and ground units suffice.

\noindent\(\bullet\)\enspace For compact uniqueness the two groups in Proposition~\ref{calc:255ah} agree because the relative affine change has precision \(u+1-j=j\). Equality on \(H^j\) alone initially only identifies the restriction. The deformation and signed separation in the next paragraph of Proposition~\ref{calcs:E4.24} are needed for the full type. For Proposition~\ref{calcs:E4.26} the normalized quadratic conjugator fixes \(1\), so \(n-1=C(\sigma-1)\) by evaluation on \(\gamma_1\). In the doubled filtration \(d=m+1-2i\ge j,\ d+2i=m+1\). Replacing the final \(\sigma\) by \(1\) in the commutator gains exactly the required lower bound \(2i\). In the recursive trace the \(V_1\) errors are of orders at least \(1-2i\) in the \(P\)-linear part and \(m+2-j-2i\ge1\) in the remainder. The former has \(P\)-trace of order \(\ge1-i\). The second-order changes to the \(\gamma_1\) trace cost \(-2m+2j+2d>0\), and \(a-i+\lceil j/2\rceil\ge a\) puts the final quadratic increment in the ordinary group. These checks permit the same uniqueness proof for different presentations. At a changed minimizing test the induction field is still of least break \(i\) by \(L_0>i\). Thus the scalar and contragredient argument of Proposition~\ref{calc:255am} can precede any nonminimizing comparison.
\end{proof}

\section{Quadratic tests and the compact comparison}\label{sec:group-E4.28}\runningguide{Part \thepart\quad\S\thesection\qquad Quadratic tests and the compact comparison}

We separate tests of low and high depth from those whose depth
coincides with that of the inducing data. In the last case the
ratio of the two factors depends on the relative position of the
leading characters.

\subsection{Stability and scalar orbits}

\begin{lemma}[Signed rank-two stability]\label{calcs:E4.28}\label{calc:255ak}
Let \(\tau,\sigma\) be supercuspidals of rank two, with conductor exponents \(f,k\), and put \(\delta=\omega_\tau,\ \omega=\omega_\sigma\). In every residue characteristic one has the individual signed identity
\begin{equation}\label{eq:calculation-118}
\fitmath{.86\linewidth}{\gamma(s,\tau\times\sigma,\psi)
      =\gamma(s,\sigma,\psi)\gamma(s,\delta\sigma,\psi)
 \quad\text{if}\quad
 b=k-f\ge\max(1,a(\delta\omega)).}
\end{equation}
Here a product of representations in the factor on the right denotes scalar twist. The bound concerns the compact identity. The corresponding arithmetic stability follows independently when the break of the higher representation is strictly more than twice the lower break.
\end{lemma}
\begin{proof}
We use \(\psi\) of conductor ideal \(\OO_F\), first with unitary data, and the equal-rank local functional equation. Give \(\tau\) the \(\psi\)-model and \(\sigma\) the \(\psi^{-1}\)-model. Compare the low input with \(B=1\boxplus\delta\), with the same central character. Both have vectors with mirabolic function \(f_0(x)={\bf1}_{\OO_F^\times}(x)\) on \(\diag(x,1)\), fixed by the lower unipotents of order \(f\). For \(\tau\) use its essential vector. For \(B\) remove the unramified Euler parameters of its essential vector by the rank-two instance of Proposition~\ref{calc:308c}: applying \(1-\alpha q^{-1/2}\,\pi(\diag(\varpi^{-1},1))\) for each unramified parameter \(\alpha\) cancels the corresponding factor of the normalized diagonal series, raising the needed lower congruence by at most one. In fact the shifted value at \(\varpi^n\) is the old one at \(\varpi^{n-1}\), so the coefficient is exactly \(\alpha q^{-1/2}\). The resulting required level is \(2\) if \(\delta\) is unramified, otherwise \(a(\delta)+1\), at most \(f\) since \(a(\delta)\le\lfloor f/2\rfloor\) by the local rank-two depth and determinant bound. Upper-left unit and integral upper-unipotent invariance are preserved. Thus the two low Whittaker functions agree on every matrix with last row \((x,y)\) for which \(y\ne0\) and \(x/y\in\pp^f\), by factoring out the lower unipotent and centre.

We use the Schwartz function
\begin{equation*}
\fitmath{.987\linewidth}{\Phi(x,y)=\psi(-\varpi^{-k}x)
                   {\bf1}_{\pp^f}(x){\bf1}_{1+\pp^b}(y)}
\end{equation*}
in the rank-two pair integral. Its support makes the original low values equal. For the ordinary coordinate Fourier transform the support of \(\widehat\Phi\) has first coordinate \(\pm\varpi^{-k}+\pp^{-f}\) and second coordinate in \(\pp^{-b}\). Since \(b>0\), the first has order exactly \(-k\). For a matrix \(g\) of last row \((x,y)\), the last row of \(w_2{}^tg^{-1}\) is \((y,-x)/\det g\), with \(w_2\) the antidiagonal permutation matrix. Thus the ratio in that last row has order at least \(k-b=f\). The low contragredient Whittaker values in the transformed integral also coincide.

For nonvanishing take the same \(f_0\) on the high input. Its right Weyl translate in the Kirillov model is a nonzero constant times \(\omega(v){\bf1}_{v_Fv=-k}\), by the rank-two standard functional equation and Mellin inversion as in Proposition~\ref{calcs:E2.8}, now at additive conductor \(\OO_F\). Parameterize the direct integral modulo the upper unipotent by \(y\diag(u,1)\bar n(x/y)\), where \(\bar n\) is lower unipotent. The low vector forces \(u\) a unit, and \(y\) is a unit by support. The absolute determinant, quotient measure density in these coordinates, and central character product on \(y\) are constant there; the last is one by the bound on \(b\). The unit average of the high function is
\begin{equation*}
\fitmath{.987\linewidth}{\int_{\OO_F^\times}(\sigma(\bar n(x/y)) f_0)(u)\,d^\times u
       =\int_{v_Fv=-k}\psi(-vx/y)\,d^\times v ,}
\end{equation*}
with multiplicative unit volume one. Indeed averaging by the upper-left diagonal units projects to the invariant part. Under \(w_2\) this is the \(\omega\)-weight projection on units, since \(w_2\diag(u,1)w_2=\diag(1,u)\). The Weyl transform of the lower translation multiplies the shell by \(\psi(-vx/y)\) and the projection is therefore the displayed shell average times the original Weyl transform. Applying \(w_2\) back proves the identity. Integration over \(x\in\pp^f\) with the indicated weight gives a positive volume times the indicator \(v/y+\varpi^{-k}\in\pp^{-f}\). For every allowed \(y\) this is a nonempty open piece of the shell. Thus the common integral is nonzero. The rank-two functional equation has identical central convention factors in the two calculations. Multiplicativity for \(B\) gives \eqref{eq:calculation-118}; unramified twists and the common central character scaling give the general normalization.
\end{proof}

We return to the quartic comparison, so \(Y\) in the
following proposition has rank four.

\begin{proposition}[A uniform bound for high quadratic tests]\label{calcs:E4.29}\label{calc:255al}
Let \(\Pi\) be a rank-four supercuspidal, \(Y\) an irreducible Weil representation with \(\det Y=\omega_\Pi=\delta\) and \(a(Y)=a(\Pi)=f\). Write \(S\) for an irreducible quadratic parameter and \(\sigma\) for its locally matched supercuspidal. Put \(k=a(S)=2+2t\), with \(t\) its depth. Then the full signed comparison holds whenever
\begin{equation}\label{eq:calculation-119}
\fitmath{.86\linewidth}{k-f\ \ge\ \max(1,a(\delta\det S)).}
\end{equation}
In this range the result on both sides is \(\gamma(s,S,\psi)^3\gamma(s,\delta S,\psi)\). This includes every \(t>f-2\), and \(t=f-2\) if \(a(\det S)\le t\). For the quartic row \(f=2m+4\), \eqref{eq:calculation-119} reads \(2t-2m-2\ge\max(1,a(\delta\det S))\). Dualize the test throughout for the alternative pair convention.
\end{proposition}
\begin{proof}
By translation of the spectral variable we may make
\(\Pi,Y\) unitary by the same real unramified twist, and
unitarize \(\sigma,S\) independently. Neither the levels nor
the central characters on units change. In particular the
principal series used for the comparison are generic.
The proof of Lemma~\ref{calc:255ak} applies with low level bound \(f\) to every generic rank-two auxiliary \(\tau\) with centre \(\delta\) and \(a(\tau)\le f\). One may use nonunitary inducing data by keeping the complex coefficients of the Euler polynomial and applying the functional equation meromorphically. The essential vector's normalized diagonal series is \(L(X,\tau)\), so translation by the reciprocal polynomial as in Lemma~\ref{calcs:E4.28} gives the unit indicator at level at most \(a(\tau)+\deg L(X,\tau)\). If the degree is two, the auxiliary is unramified. For degree one it is either an unramified twist of Steinberg, or there is just one ramified inducing line and its conductor is \(a(\delta)\le 1+\lfloor(f-4)/4\rfloor\). For degree zero no translation is required. Hence the needed level is always at most \(f\), including dyadic twists whose squares have smaller conductor. The same applies to \(1\boxplus\delta\). The direct and dual support proof uses only this level bound, the common centre and \(k-f\ge\max(1,a(\delta\det S))\). It gives
\begin{equation*}
\fitmath{.987\linewidth}{\gamma(s,\sigma\times\tau,\psi)
                =\gamma(s,\sigma,\psi)\gamma(s,\delta\sigma,\psi).}
\end{equation*}
Both factors on the right have conductor \(k\), since \(t>(f-2)/2>(f-4)/4\). The two Euler factors and their duals are trivial. This is the auxiliary identity needed for Proposition~\ref{calc:308c}, with exponent \(2k\).

For clarity the remaining argument of Proposition~\ref{calcs:A3.4}, Lemma~\ref{calc:308e} works at this bound as follows. At conductor ideal \(\OO_F\), compare \(\Pi\) with \(1\boxplus1\boxplus1\boxplus\delta\) using the common mirabolic vectors of level \(f\). The latter vector exists by the Hecke-polynomial construction in Proposition~\ref{calcs:A3.4} with at most three increases from \(a(\delta)>0\), or four from level zero. For the adjoining character \(\lambda\) take a sufficiently large conductor \(L\). The auxiliary standard factors after twisting by \(\lambda\) are common by strict scalar stability, uniformly since \(a(\tau)\le f\), also for Steinberg by the line factors. For \(\Sigma=\sigma\boxplus\lambda\) the common auxiliary factors have the required form \(Cq^{-2\kappa s}\) with \(\kappa=L+k\). In the Jacquet--Shalika calculation of Proposition~\ref{calcs:A3.4} both Fourier grades \(\kappa-f,\kappa-\max(1,a(\delta))\) are at least \(f\) for large \(L\). The three lower-row grades are at least \(\kappa,\kappa-L=k,\ f\); these all suffice by \eqref{eq:calculation-119}. Thus the two compact sources have equal factors against \(\Sigma\). Compact high scalar stability at equal centre cancels the adjoining character; multiplicativity evaluates the remaining factor of the principal series. This calculation uses the two-coordinate test in Lemma~\ref{calcs:E4.28} in place of a signed dyadic supercuspidal pair theorem for the auxiliaries.

On the Weil side \(Y-3-\delta\) has dimension zero, determinant one and largest break at most \((f-4)/4\). By \eqref{eq:calculation-119} one has \(t>(f-2)/2>2(f-4)/4\), so \cite[4.6]{DeligneHenniart} gives the same product. The conductors are \(4k\), all relevant Euler factors are one and the determinant gives the same additive-character scaling. Finally \(a(\det S)\le1+\lfloor t\rfloor\) and the corresponding determinant bound for \(Y\) imply the stated special cases of \eqref{eq:calculation-119}.
\end{proof}

\begin{proposition}[Scalar orbits and duality of the split correspondence]\label{calcs:E4.30}\label{calc:255am}
The class bijection of Proposition~\ref{calc:255aj} extends canonically to all scalar translates. It commutes with duality and is independent of the additive character. It preserves all standard factors and all signed minimizing quadratic comparisons on these translates. In addition Proposition~\ref{calc:255al} holds after any simultaneous inverse twist of the two tensor inputs for which its bound holds.
\end{proposition}
\begin{proof}
Indeed a character \(\mu\) carrying one scalar-minimal representative to another must have height \(<m/2\), since the depth \(m/2\) is strictly half-integral and a higher twist would dominate. Multiplying both entries of the pair with dualized test by \(\mu\) preserves every pair factor on each side and translates the entire minimizing locus. The translated \(T\mu\) is an induction from the same \(P\) and its conjugate ratio is unchanged. Its Swan remains \(m\). Thus its least inducing break is the same by Proposition~\ref{calcs:E4.26}, and the translated quartic still belongs to the split family. Arithmetic uniqueness Proposition~\ref{calc:255ai} at this translated test, using the determinant and signed minimizing factors, implies that the parameter of \(\Pi\mu\) is \(Y_{\rm corr}\mu\). This includes self-twists. The same argument with the inverse class map proves independence of the choice of minimal representative in both directions for arbitrary scalar translates.

On passing to the contragredient of both inputs, the local functional equations at \(\psi^{-1}\) give the corresponding signed identities by inversion at \(1-s\). The minimum and split condition persist, so Proposition~\ref{calcs:E4.25} again gives the dual parameter. A change of additive character multiplies each factor by a quantity determined by ranks, determinants and the rescaling scalar, identical on the two sides. Hence the same uniqueness proves independence of the additive character. These arguments need no prior comparison of the remaining nonminimizing roots.

For clarity put \(t_0=m/2\). In checking the remaining nonminimizing pairs at a scalar-minimal source, the search over full depths is bounded independently of any unramified twists. In the tensor convention the only tests still requiring comparison after Proposition~\ref{calcs:E4.29} have
\begin{equation*}
\fitmath{.987\linewidth}{t\le 2m+2,\qquad
 2t-2m-2<\max(1,a(\omega_\Pi\det S)).}
\end{equation*}
At equal depth \(t=t_0\), the remaining excesses are \(h<d\le m\), where \(h=(u-1)/2,\ S(T,T')=m+d\); at \(d<L_0\) they all have the single-field form \(\Ind_{P/F}(\chi\lambda^{-1})\) with \(\Sw_P\lambda=d\). Indeed a nonsplit restriction to \(P\) would force both slopes after division by \(\chi\) at least \(L_0\), giving \(d\ge L_0\); otherwise Mackey gives the two heights \(d,L_0\). For \(d\ge L_0\) one must also allow other inducing fields and primitive tests. For fixed \(F,m,u\) the depth bounds give finitely many test classes up to unramified twist by the local rank-two classification. The bounds specify what remains in a uniform proof at arbitrary \(m\).
\end{proof}

\subsection{Low quadratic tests and resultants}

\begin{proposition}[Low quadratic factorization]\label{calcs:E4.31}\label{calc:255an}
Let \(\Pi\) be a dyadic quartic with the type of \eqref{calc:247a}, \(m>1\) odd, and any allowed \(u\). For any supercuspidal quadratic test \(\tau\) of full depth \(t<m/4\), in the tensor convention, one has the signed compact factorization
\begin{equation}\label{eq:calculation-120}
\fitmath{.86\linewidth}{\gamma(s,\Pi\times\tau,\psi)
           =\gamma(s,\Pi,\psi)\gamma(s,\Pi\omega_\tau,\psi).}
\end{equation}
Consequently whenever the quartic determinant and all scalar factors have been matched, this gives the full signed comparison at these quadratic tests.
\end{proposition}
\begin{proof}
Indeed on the Weil side apply \cite[4.6]{DeligneHenniart} to \(S-1-\det S\) against the irreducible quartic of break \(m/2>2t\). The Euler factors are one and the common pair Swan is \(4m\). This applies in particular to Proposition~\ref{calc:255aj} and to simultaneous inverse scalar translates.

We give the compact calculation using the two different block precisions in the proof of \eqref{calc:275a}. Write \(a=(m+1)/2\), \(\psi_a(x)=\psi_F(\varpi^{-a}x)\), and \(\psi_0(x)=\psi_F(\varpi x)\), of conductor ideal \(\OO_F\). We use \(\mathcal P^r\) for the period-two chain powers of \eqref{calc:275a} in basis \(1,z\), \(K_r=1+\mathcal P^r\); the two weights are \(0,1\). Put \(H=\varpi e_{12}\) and \(\kappa(M)=\psi_a(\tr(HM))\). In \eqref{calc:275a}'s half-integral chart we take \(h=a,\ Z=M_z,\ Z'=e_{21}\), so the second polynomial is \(X^2\). Its occurrence here specifies a right character on a small group. The two actual low tests will be \(\tau\) and \(B_0=1\boxplus\omega_\tau\).

\proofstep{1}{The test functions}\hypertarget{proofstep:6107343}{}  We may assume unitary data. Put \(r=\lceil a/2\rceil,\ s_0=\lfloor a/2\rfloor+1\), so \(r+s_0=a+1\). The hypothesis and half-integrality give
\begin{equation*}
\fitmath{.987\linewidth}{a(\tau)=2+2t\le a+1,\qquad a(\omega_\tau)\le1+\lfloor t\rfloor\le r .}
\end{equation*}
For each test take the unit-indicator vector of Lemma~\ref{calc:255ak} at \(\psi_0^{-1}\) and conjugate the argument by \(\diag(\varpi^{-a-1},1)\), giving the character \(\psi_a^{-1}\). These scaled functions are right invariant by all integral lower unipotents, since the lower entry before scaling back has gained \(a+1\) powers of \(\varpi\). They agree on upper triangular matrices times those lower unipotents, with the same central character. Project on the right to the upper character \(u\mapsto\psi_a(-u)\) on \(n_2(\pp_F^{s_0})\) by averaging with the opposite weight. The value at one stays one. For \(\bar n(x)\) with \(x\in\OO_F\), use
\begin{equation*}
\fitmath{.987\linewidth}{\bar n(x)n_2(u)
   =n_2\big(u/(1+xu)\big)
      \diag((1+xu)^{-1},1+xu)
      \bar n\big(x/(1+xu)\big).}
\end{equation*}
The diagonal fixes the scaled functions by upper-left unit invariance and the centre bound. The substitution \(u\mapsto u/(1+xu)\) preserves measure and changes \(u\) by order at least \(2s_0\ge a+1\). Thus integral lower invariance persists. On upper triangular matrices the projection restricts the diagonal ratio of units to \(1+\pp_F^r\), by additive orthogonality. In particular the projected functions agree on the entire upper triangular times integral lower set. Diagonal elements congruent to one modulo \(\pp^r\) preserve the projected vector on the right, since \(r+s_0=a+1\). The upper entries of \(\mathcal P^a\) have order at least \(s_0\), the diagonal entries at least \(r\), and the lower entries are integral. By triangular elimination the right law on \(K_a\) is exactly \(\psi_a(-\tr(Z'(k-1)))\), with the upper-entry division by a diagonal unit invisible by the same bound.

\proofstep{2}{Source vector and ordinary right laws}\hypertarget{proofstep:6109430}{}  Start with the generic vector \(W\) of \eqref{calc:262a}. In the physical basis \(1,b,y,by\) the matrix of \(b\) is exactly
\begin{equation*}
\fitmath{.987\linewidth}{\begin{pmatrix} Z&M_{A(z)}H\\ H& Z+M_{B(z)}H\end{pmatrix}.}
\end{equation*}
This follows from \(b^2=(\Tr z)b-Nz+\varpi y\) and \(y^2=A(b)+B(b)y\). The right law on \(\diag(K_a,1)\) is the trace law of \(Z\) by physical grade \(2a=m+1\). On \(\diag(1,K_m)\) it is also that of \(Z\): \(M_{B(z)}H\) has order at least two and \(m+2=2a+1\), the trace threshold for \(\psi_a\). The lower block \(n_-(\mathcal P^m)\) acts trivially since its physical grade is at least \(2m+\delta\) and \(M_{A(z)}H\) has order at least two. These statements use only the ordinary radical of the genuine quartic. In particular no inequality \(\delta>m\) is needed.

Take \(Q=Q_0+Q_1Z,\ Q_0=Nz/\varpi,\ Q_1=-\Tr(z)/\varpi\), with \(Q_0\) a unit and \(Q_1\) integral. Write \(Q'=Q_0+Q_1Z'\) and \(C=Q'-Q=Q Q_1H\); then \(Z'=Z+QH\). Take the translated average
\begin{equation*}
\fitmath{.987\linewidth}{W_Q(g)=\operatorname{avg}_{R\in\mathcal P^a}
                         \kappa(-R) W(g n_+(Q+R)).}
\end{equation*}
Its right law on \(n_+(\mathcal P^a)\) is \(\kappa\), and on \(\diag(K_a,1)\) it is the trace law of \(Z+QH=Z'\). For the latter assertion change \(Q+R\) to \(k(Q+R)\) in the average. On \(n_-(\mathcal P^m)\) and \(\diag(K_m,K_m)\) the laws are exactly
\begin{equation*}
\fitmath{.987\linewidth}{\kappa(-QD'Q),\qquad
    \psi_a\tr\big((Z+QH)(k_1-1)+(Z-HQ)(k_2-1)\big),}
\end{equation*}
respectively. Indeed \eqref{calc:267b} reparametrizes the ball by \(M\mapsto M(1+D'M)^{-1}\), an isometric bijection for \(D'\in\mathcal P^m\). The diagonal correction has trace against \(Z\) zero to the required precision by \(ZQ=QZ\), and the weight change has linear term \(-QD'Q\); replacing \(M\) by \(Q\) in these corrections or discarding terms with two small factors costs order at least \(a+m\ge2a\) before the factor \(Z\) or \(H\). This proves the laws even though the averaging ball is wider than \(\mathcal P^m\).

\proofstep{3}{Matching direct and dual integrals}\hypertarget{proofstep:6111621}{}  On the direct side use the row cut of \eqref{calc:275a} with both grades \(a\). It uses only the upper law at that grade and the first diagonal and test laws there. The last row lies in \(e_2^t+e_2^t\mathcal P^a\); the test upper character cuts the remaining diagonal to \(1+\pp^r\). On the single cell \(N_2K_a\) the opposite right laws cancel, and the identity value is \(\kappa(Q)\ne0\). Thus the direct integrals coincide and are nonzero.

On the dual side use the column cut in \eqref{calc:275a} with averaging precision \(m\) in the right laws and complementary precision \(2a-m=1\). Only the right laws at \(\mathcal P^m\) enter that cut. In particular the lower first-row variation confines the column to \(C+\mathcal P^1 e_{22}\), and arbitrary lower variation gives \(g^{-1}e_1+(Q')^2 e_1\in\mathcal P^1 e_1\). The same coefficient identity \(Q'HQ'+[Z,C]=(Q')^2H\) applies. The discarded terms against \(Z,H\) have order at least \(1+m+1=2a+1\). The test upper character on \(K_m\) forces the remaining diagonal to one modulo \(\pp\) since \(Z'_{21}=1\). Hence the dual domain reduces to \(N_2 K_1(-Q'^2)^{-1}\). Its lower-right entry is a unit and the lower-left entry integral, because \(Q'\) is lower triangular with unit diagonal. Throughout this set the two test functions agree by the preceding projection argument. The source function is the very same on both sides of the comparison, so no value of the source at a lower block of grade zero needs to be specified. These support arguments use only character orthogonality and remain valid for the generic principal series \(B_0\). The central transports of \eqref{calc:275a} and the functional-equation signs are identical since the centres agree. Multiplicativity for \(B_0\) proves \eqref{eq:calculation-120}.
\end{proof}

\begin{corollary}[An enlarged range of low quadratic tests]\label{calcs:E4.32}\label{calc:255ao}
In Proposition~\ref{calc:255aj}, with \(m\le u<2(m-2i)\), the individual signed comparison of Proposition~\ref{calc:255an} extends to
\(4t<m+i .\)
There is no additional condition on the centre of the test. At a scalar-minimal source this also handles all twists of such tests by characters of height \(<m/2\), by moving the twist to the source via Proposition~\ref{calc:255am}.
\end{corollary}
\begin{proof}
\proofstep{1}{Arithmetic stability below the quartic break}\hypertarget{proofstep:6113978}{}  Put \(Y=\Ind_{P/F}(\chi R_{\rm corr})\). The inner parameter has break \(m-i\), as \(R_{\rm corr}\) has break \(u/2<m-2i\). All breaks of \((S-1-\det S)|_{W_P}\) are at most \(\max(t,2t-i)\), strictly below \((m-i)/2\) by \(m>4i,\ 4t<m+i\). This virtual representation has dimension zero and determinant one. \cite[4.6]{DeligneHenniart} over \(P\), followed by induction in dimension zero, gives precisely \eqref{eq:calculation-120} on the arithmetic side. All tensor inputs here have the nonzero dominant quartic break, so this includes the conductor and both Euler factors.

\proofstep{2}{Projected compact vectors and support}\hypertarget{proofstep:6114584}{}  Keep the notation of Proposition~\ref{calcs:E4.31}. Put
\(g=\max(0,1+2t-a),\qquad l=\max(1,2g),\qquad b=2a-l .\)
We have \(2g<i+1,\ g\le\lfloor i/2\rfloor,\ a\ge2i+1,\ a\le b\le m\). For \(g=0\) use Proposition~\ref{calcs:E4.31} directly. Otherwise
\begin{equation*}
\fitmath{.987\linewidth}{a(\tau)=a+1+g,\qquad
 a(\omega_\tau)\le 1+\lfloor(a+g-1)/2\rfloor\le s_0+g.}
\end{equation*}
The scaled unit vectors of Proposition~\ref{calcs:E4.31} for \(\tau\) and \(1\boxplus\omega_\tau\) are right invariant under \(\bar n(\pp^g)\). This persists after the upper projection, since \(g+2s_0\ge a+1\) and \(1+xu\) in the lower-upper factorization has depth at least \(g+s_0\). Their projected values agree whenever the bottom-right entry is nonzero and the ratio of the bottom-left to bottom-right entries is in \(\pp^g\).

Write \(\eta\) for the actual common central character in the Whittaker functions used with \(\psi_a^{-1}\), allowing for duality. For \(y,v\in U_F^r\), right translation by \(\diag(y,v)\) now acts by \(\eta(v)\). Indeed the scaled vectors have this law and changing the upper integration variable by \(y/v\) preserves the weight since \(r+s_0=a+1\). Choose \(c\) with
\begin{equation*}
\fitmath{.987\linewidth}{\eta(1+x)=\psi_a(-cx)\quad (x\in\pp^r),\qquad
 v_F(c)\ge a-\lfloor t\rfloor\ge\max(1,g).}
\end{equation*}
Such a coefficient exists by \(2r>\lfloor t\rfloor\) and trace duality, with zero allowed. Thus the right law on \(K_a\) in Proposition~\ref{calcs:E4.31} holds with
\begin{equation*}
\fitmath{.987\linewidth}{Z'=\begin{pmatrix}0&0\\1&c\end{pmatrix},\qquad
 Q_0=Nz/\varpi,\quad Q_1=(c-\Tr z)/\varpi .}
\end{equation*}
Indeed factor off the upper unipotent using the lower-right entry as pivot. The lower entry has order at least \(\lfloor a/2\rfloor\ge g\) and the division in the upper character costs \(s_0+r\). The identities \(Z'=Z+QH,\ Q'=Q_0+Q_1Z'\) continue to hold.

We use the identical source average over \(\mathcal P^a\), with these new \(Q_i\). In the dual calculation replace the precision \(m\) in the right laws by \(b\). The physical grades of the second diagonal and lower radical are at least \(2b\ge m+1\). The two omitted blocks \(M_{A(z)}H,M_{B(z)}H\) have chain orders at least \(l+1\) since \(\delta>4i,\ v_EB\ge(\delta+1)/2\); pairing with \(\mathcal P^b\) therefore costs at least \(2a+1\). The translation errors still vanish by \(a+b\ge2a\). The direct cut is unchanged and the dual cuts of \eqref{calc:275a} now use \(l+b=2a\), giving the two domains
\(N_2K_a,\qquad N_2K_l(-Q'^2)^{-1}.\)
The lower-left entry of \(Q'^2\) is \(2Q_0Q_1+cQ_1^2\), of order at least \(g\) since \(i\le2v_F(2)\); both diagonal entries are units. The lower-left entries of \(K_l\) also have order at least \(g\). Thus both domains are in the equality set of the projected test functions. As in Proposition~\ref{calcs:E4.31} the direct value is nonzero, and the equal centres give identical transports and signs. This proves the compact product and finishes the comparison.
\end{proof}

\begin{proposition}[The resultant at shallower quadratic tests]\label{calcs:E4.36}\label{calc:255as}
Let \(\Pi\) be the actual dyadic quartic type of \eqref{calc:247a} and \eqref{calc:254a}, with \(m>1\) odd and \(2m-u>0\). For a quadratic supercuspidal test \(\tau'\) of full depth less than \(m/2\), use its coefficient \(\gamma'\in P'\) and field label \(\Lambda'\), with the normalization described below. Then
\begin{equation}\label{eq:calculation-121}
\fitmath{.86\linewidth}{w_F(\Pi\times(\tau')^\vee,\psi_F)
  =\lambda_D(f_{\gamma'}(\beta))^{-1}\,
      \Lambda'(f_\beta(\gamma'))\,
       \psi_F\!\left(2\Tr_{D/F}\beta
                     -4\Tr_{P'/F}\gamma'\right).}
\end{equation}
Here the polynomials are monic characteristic polynomials. The formula includes scalar translates and depth-zero cores.
\end{proposition}
\begin{proof}
Write \(m=2a-1\), \(\delta=2m-u\), \(D=F[b]\),
\(\beta=\varpi^{-a}b\), and let \(t<m/2\) be the full
depth of \(\tau'\). Choose the actual companion presentation of \eqref{calc:275a} at \(h=a\), so \(z'=\varpi^a\gamma'\), where \(\gamma'\) is a quadratic coefficient for the unscaled additive character \(\psi_F\) of conductor \(\pp_F\). We use a scalar shift of a minimal coefficient for a scalar-lowered input; for a depth-zero core use an integral generator of the unramified quadratic with regular residue. Write \(P'=F[z']\). On \(F^\times U_{P'}^1\) denote by \(\Lambda'\) the scalar action of the test type, including any scalar twist by the norm. This action on principal units is part of its simple character (trivial on them for a depth-zero core). 
The proof below also yields a direct comparison with a principal test in terms of a single lower-unipotent coordinate, which can be used without any identification of the quadratic compact field.

\proofstep{1}{Two different source diagonal laws}\hypertarget{proofstep:6119897}{}  In the notation of Proposition~\ref{calc:255an} write \(P^n=\mathcal P^n,\ K_n=1+P^n,\ H=\varpi e_{12}\), and \(\kappa(X)=\psi_a(\tr HX)\). Let \(Z=M_z\), and let \(Z'\) be the companion of \(z'\). Define
\begin{equation*}
\fitmath{.987\linewidth}{Q_0+Q_1 X=(f_z(X)-f_{z'}(X))/\varpi,\quad
 Q=Q_0+Q_1 Z,\quad Q'=Q_0+Q_1 Z',\quad C=Q'-Q .}
\end{equation*}
Then \(Z'=Z+QH,\ Q'=Q(1+Q_1H),\ C=Q Q_1H\). The scaled test has norm of order at least two and trace in \(\pp_F\), so \(Z'\in P^1,\ Q_0\in\OO_F^\times,\ Q_1\in\OO_F\). In blocks, unadorned \(A,B\) denote \(A(Z),B(Z)\) from \eqref{calc:254a}. Put
\(M=-Q'^2+A(Z')+Q' B(Z').\)
The constant terms of \(A,B\) lie in \(\pp_F\), and the linear coefficients are integral. Hence \(M\) is a unit of \(P^0\) commuting with \(Z'\), with \(M(z')\) in the field equal to a ground unit times a principal unit. We use \(M\) for this field element as well.

Start with the weighted source \(W\) of \eqref{calc:262a}, \(W(1)=1\), and the same translate \(W_Q\) as Proposition~\ref{calcs:E4.31}, averaging on \(R\in P^a\) with weight \(\kappa(-R)\). For \(a\le b_0\le 2a-1\), its right laws on the upper block of order \(a\), the first diagonal of grade \(a\), the second diagonal of grade \(b_0\), and the lower block \(D'\in P^{b_0}\), respectively, are
\begin{equation}\label{eq:calculation-122}
\fitmath{.86\linewidth}{\kappa,\qquad
 \psi_a\tr(Z'(k_1-1)),\qquad
 \psi_a\tr((Z+BH-HQ)(k_2-1)),\qquad
 \psi_a\tr\!\left((AH+QBH-QHQ)D'\right).}
\end{equation}
Indeed at these grades the diagonal and lower laws of the original vector are ordinary using the matrix
\begin{equation*}
\fitmath{.987\linewidth}{b=\begin{pmatrix}Z&AH\\H&Z+BH\end{pmatrix}.}
\end{equation*}
Both diagonal physical grades are at least \(2a=m+1\), and the lower grade is at least \(2a+\delta\). Translation gives the diagonal laws as in \eqref{calc:275a}. In \eqref{calc:267b} the first-order diagonal changes for the lower law are \(-QD'\) and \(D'Q\), cancelling against \(Z\) by commutation. The second diagonal adds \(\tr(QBH D')\); the original lower law adds \(\tr(AH D')\). Translation of the averaging weight adds \(-\tr(QHQ D')\). The averaging coset is preserved bijectively by \eqref{calc:267b}, with inverse using \(-D'\). Terms with two increments or involving \(R D'\) have order at least \(2a\) before a coefficient of positive grade, and are invisible under \(\psi_a\).

\proofstep{2}{The two cuts}\hypertarget{proofstep:6122476}{}  For the test take a normalized Whittaker function of \((\tau')^\vee\) with character \(\psi_a^{-1}\), right law \(\psi_a(-\tr(Z'(k-1)))\) on \(K_a\), and the inverse type label on the right at \(M\). The first law is the quadratic construction in the half-integral chart of \eqref{calc:275a}. For the second, start there with a vector in the type, on which the ground and principal field units act scalarly. This is true also in even level because these units are in the centre times the group of the simple character. The companion basis change and scalar shift transport the field action, including the determinant twist. The probability projection to the first law keeps \(W_{\rm test}(1)=1\) as in \eqref{calc:275a}, and preserves the second law: \(M\) normalizes \(K_a\) and commutes with \(Z'\). In the depth-zero case its principal field unit is in the first congruence subgroup in the unscaled lattice.

We use the direct and dual coordinates of \eqref{calc:262a}, \eqref{calc:275a}, and put \(l=2a-b_0\). The direct row and upper cuts at grade \(a\) give exactly the cell \(N_2K_a\) with constant product \(\kappa(Q)\). For clarity, the right upper-block law pairs the last row of \(g\) with every \(R\in P^a\), forcing that row into \(e_2^t+e_2^t P^a\). Writing \(g=n\diag(c,1)k\), \(k\in K_a\), the test upper character forces \(c\) congruent to one modulo the diagonal ideal of \(P^a\); this uses \(Z'_{21}=1\). The two right laws cancel on that cell.

In the dual chart at \(P(g)n_+(C')\), first-row lower translations \(D'=e_1 r\in P^{b_0}\) give exactly the same column cut as in \eqref{calc:275a}, since \(H e_1=0\) kills the two new terms of \eqref{eq:calculation-122}. Thus \(C'\in C+P^l e_{22}\). For arbitrary lower \(D'\), use \(p=1+C'D'\) and the free variable \(D'p^{-1}\) as in \eqref{calc:275a}. The right diagonal is \(\diag(p,(1+D'C')^{-1})\). Compared to \eqref{calc:275a}, subtraction of the new lower phase and the extra second diagonal phase changes the coefficient by
\(-AH-QBH-CBH=-AH-Q'BH\).
All replacements of \(C'\) by \(C\) in these terms and of \(D'\) by the free variable have order at least \(l+b_0+1=2a+1\), or \(2b_0+1\), against the additive character. The free variable in the left upper block is retained exactly. Thus the pairing coefficient becomes
\begin{equation*}
\fitmath{.987\linewidth}{g^{-1}H+Q'HQ'+[Z,C]-AH-Q'BH
             =(g^{-1}-M)H .}
\end{equation*}
Here \(A(Z)H=A(Z')H\) and \(B(Z)H=B(Z')H\) since both generators send \(e_1\) to \(e_2\). Trace duality gives \(g^{-1}e_1-Me_1\in P^l e_1\). Hence \(gM=n\diag(1,c)k\), \(k\in K_l\). Commuting the test upper character on \(K_{b_0}\) through \(M\) and \(k\) is legitimate by \(MZ'=Z'M\) and \(l+b_0=2a\). As in \eqref{calc:275a} this forces \(c^{-1}\) congruent to one modulo the diagonal ideal of \(P^l\). The domain is therefore contained in \(N_2 K_l M^{-1}\).

\proofstep{3}{Evaluation on the single dual cell}\hypertarget{proofstep:6125440}{}  Take \(b_0=l=a\). Write \(X=y-Q(b)\in D^\times\), a unit. In the basis \(1,b,y,by\), the field multiplier is exactly
\begin{equation*}
\fitmath{.987\linewidth}{M_X^D=
 \begin{pmatrix}
 -Q&A(1+(B_1-Q_1)H)\\
 1-Q_1H&E_0
 \end{pmatrix},
 \qquad E_0=B-Q+[A_1+(B_1-Q_1)B]H .}
\end{equation*}
This follows by subtracting \(Q_0+Q_1 b\) from multiplication by \(y\) in \eqref{calc:262a}. Put \(g_0=M^{-1}\) and \(P(g)=\left(\begin{smallmatrix}0&I\\g&0\end{smallmatrix}\right)\). Direct multiplication yields
\begin{equation*}
\fitmath{.987\linewidth}{N_0=P(g_0)n_+(Q')M_X^D
       =\begin{pmatrix}1-Q_1H&E_0\\0&1+(B_1-Q_1)H\end{pmatrix}.}
\end{equation*}
Indeed the lower-left entry vanishes by \(Q'(1-Q_1H)=Q\). For the lower-right entry use
\(A(1+(B_1-Q_1)H)+Q'E_0=M(1+(B_1-Q_1)H),\)
by \(A(Z')=A+A_1 QH,\ B(Z')=B+B_1 QH,\ H^2=0\). The three weighted simple-root entries of \(N_0\) sum to \(\varpi(2B_1-3Q_1)\).

Let \(\mathcal I=M_2(P^a)\) denote the four-block ideal in \(M_2(P^0)\). For all \(Y\in\mathcal I\),
\(W(1+Y)=\psi_a\tr(bY).\)
In fact upper-block, diagonal, lower-block elimination uses the left Whittaker law and the ordinary right laws, with errors in \(M_2(P^{2a})\) killed by the positive grade of all four coefficient blocks. This equality of values at one suffices; no right character on the entire block ideal is presumed. Both \(N_0,M_X^D\) are units of \(M_2(P^0)\). For \(g=k M^{-1}, k\in K_a\), and \(C'=C+C_1,\ C_1\in P^a e_{22}\), insert \(M_X^D\) on the right at cost \(\lambda_D(X)^{-1}\). After \(N_0\) on the left, the two remaining factors are
\begin{equation*}
\fitmath{.987\linewidth}{N_0^{-1}\diag(1,k)N_0,\qquad
            (M_X^D)^{-1}n_+(C_1+R) M_X^D .}
\end{equation*}
Both belong to \(1+\mathcal I\). Their phases multiply by the preceding value formula, as product increments are invisible. The second gives \(\kappa(R)\) by cyclicity, because \(M_X^D\) commutes with \(b\) and \(\kappa(C_1)=1\). It cancels the averaging weight. The first gives \(\psi_a\tr(Z'(k-1))\): the lower-right block of \(N_0 bN_0^{-1}\) is \(g_0(Z+Q'H)g_0^{-1}=Z'\). The test at \(k M^{-1}\) cancels this phase and supplies \(\Lambda'(M)\) by the commuting right actions. Thus the whole dual cell contributes one phase with positive volume.

Division by the direct phase \(\kappa(Q)=\psi_a(\varpi Q_1)\) leaves
\(\lambda_D(X)^{-1}\Lambda'(M)\psi_a(\varpi(2B_1-4Q_1))\).
The weighted change of basis, additive rescaling and JPSS sign from \eqref{calc:262a} replace \(X,M\) by \(\varpi^{-m}X,-\varpi^{-2m}M\) respectively. These are \(f_{\gamma'}(\beta)\) and \(f_\beta(\gamma')\) by \eqref{calc:254a}. The cubic coefficient of \eqref{calc:254a} and \(\Tr z'=\Tr z+\varpi Q_1\) identify the additive phase in \eqref{eq:calculation-121}. This proves \eqref{eq:calculation-121} for unitary data and hence after unramified variation.

\proofstep{4}{Comparison in lower coordinates}\hypertarget{proofstep:6128402}{}  Suppose \(1\le q=1+2t-a\le\lfloor a/2\rfloor\), with no constraint on \(\delta\). We use the two projected test vectors of Corollary~\ref{calc:255ao}, with \(Z'=e_{21}+c e_{22}\) for their common right character. The construction of those vectors uses only \(q\le\lfloor a/2\rfloor,\ a(\tau')=a+1+q,\ a(\omega_{\tau'})\le1+\lfloor(a-1+q)/2\rfloor\). Define \(Q,Q',C,M\) for this new matrix \(Z'\) as above. Take \(l=2q,\ b_0=2a-2q\). The proof of \eqref{eq:calculation-122} and both cuts still applies; the field evaluations are unnecessary. Write \(W_{\rm raw}\) for the scaled unit-indicator vector of the dual supercuspidal test before its upper projection, normalized at one. The result is
\begin{equation}\label{eq:calculation-123}
\fitmath{.86\linewidth}{\frac{\gamma(s,\Pi\times(\tau')^\vee,\psi)}
      {\gamma(s,\Pi,\psi)\gamma(s,\Pi\omega_{\tau'}^{-1},\psi)}
       =W_{\rm raw}\!\left(\bar n(-M_{21}/M_{22})\right).}
\end{equation}
Indeed on the dual domain, remove the common left upper unipotent and central action and write the remaining representative as \(\diag(y,1)\bar n(x)\) with \(y\) a unit. Here \(x/y\equiv-M_{21}/M_{22}\bmod\pp^q\): this is exact at the lower triangular matrix \(M^{-1}\), and \(K_{2q}\) preserves the residue class. For each upper averaging variable \(u\in\pp^{\lfloor a/2\rfloor+1}\), write
\begin{equation*}
\fitmath{.987\linewidth}{\diag(y,1)\bar n(x)n(u)=
 n(yu/(1+xu))\, (1+xu)I_2\,
 \bar n(x(1+xu)/y)\,\diag(y/(1+xu)^2,1).}
\end{equation*}
The last diagonal fixes both raw seeds on the right, their central and left upper laws agree, and the lower parameter is constant modulo \(\pp^q\). The principal test has integral lower invariance because its unit-indicator level is at most \(a+1\). Thus the two projected values are pointwise proportional by the displayed raw value. The direct integrals coincide and are nonzero by the direct cut; this proves \eqref{eq:calculation-123} by the functional equations. The same argument for \(\tau_0\boxplus\tau_0\) as source uses \(M_0=-Q'^2\), by the split source of \eqref{calc:275a}. Consequently the ratio for this split reference is the square of the corresponding rank-two pair ratio. Equality of the two lower coordinates modulo \(\pp^q\) suffices to transplant that square, even when the coordinates themselves are nonzero.
\end{proof}

\subsection{High tests and the equal-depth ratio}

\begin{proposition}[Stability for high quadratic tests]\label{calcs:E4.39}\label{calc:255av}
Let \(\Pi\) have the dyadic higher even type of \eqref{calc:247a} and write \(\omega=\omega_\Pi\). For every quadratic supercuspidal tensor input \(\sigma\) of depth \(t>m\), one has the signed identity
\begin{equation}\label{eq:calculation-124}
\fitmath{.86\linewidth}{\gamma(s,\Pi\times\sigma,\psi)
             =\gamma(s,\sigma,\psi)^3\gamma(s,\omega\sigma,\psi).}
\end{equation}
There is no additional conductor restriction on the joint centre. In particular the arithmetic comparison holds for any irreducible quartic of depth \(m/2\) and determinant \(\omega\): apply 4.6 against \(Y-3-\omega\), whose breaks are strictly below \(t/2\), and use the distinct depths for conductors and Euler factors. This requires neither a lower bound on \(\delta=2m-u\) beyond positivity nor a marked induction hypothesis.
\end{proposition}
\begin{proof}
We give the new source vectors for the calculation of \eqref{calc:275a}. We use \(c=\lceil t\rceil,\ a=(m+1)/2,\ \Delta=c-a\). For half-integral nonintegral \(t\), take \(P^j=\frP_2^j,\ \nu=\varpi,\ l=b_0=c\). At integral \(t\), take \(P^j=\varpi^j M_2(\OO_F),\ \nu=1,\ l=\lceil c/2\rceil,\ b_0=\lfloor c/2\rfloor+1\). Write \(K_j=1+P^j,\ H=\nu e_{12}\). The generic character has weights \(1,\nu,1\) for \(\psi_c\). Take both source companions to be \(Z=e_{21}\), so their polynomial is \(X^2\). This specifies just the required right laws.

We use the original vector \(W\) of \eqref{calc:262a} in the basis \(1,b,y,by\), and change it to \(W(DgD^{-1})\), where
\begin{equation*}
\fitmath{.987\linewidth}{D=\diag
         (1,\varpi^\Delta,\varpi^{2\Delta+1}/\nu,\varpi^{3\Delta+1}/\nu).}
\end{equation*}
It has the stated generic character and value one. The physical weights of this basis in ground orders are
\begin{equation*}
\fitmath{.987\linewidth}{(0,w+\epsilon,2w+\delta/4,3w+\epsilon+\delta/4),
      \quad w=t-m/2,\quad \epsilon=c-t .}
\end{equation*}
Every integral strictly lower root in the two diagonal blocks raises physical order by at least \(w>m/2\). Every lower off-diagonal block in \(P^0\) does also: for its \(12\) entry, the only possible loss \(\epsilon=1/2\) is compensated by its required factor of \(\varpi\). Hence all these lower groups fix the vector on the right by the ordinary law, since their physical grade is strictly above \(2m\). Diagonal entries of \(K_l\) are congruent to one at ground order \(\ge\lceil c/2\rceil>m/2\), so those diagonal units fix it too.

For the reference \(\Sigma=1\boxplus1\boxplus1\boxplus\omega\) take a section from the lower Borel. Choose a sufficiently large integer \(D_0\) and let \(J_0\) be the integral invertible matrices lower triangular modulo \(\pp^{D_0}\). The character \(j\mapsto\omega(j_{44})\) of \(J_0\) is well-defined for \(D_0\ge a(\omega)\). The section supported on \(B^-J_0\), with this right law and value one at the identity, is compatible with normalized induction. Its Whittaker integral is nonzero at the identity: on the upper unipotent the support is the subgroup of entries of grade at least \(D_0\), by lower elimination, and the generic character is trivial there for \(D_0\) large. Normalize to one. The reference has all the same lower and diagonal invariances by \(a(\omega)\le a\). We can take unitary data throughout and vary by unramified twists.

Thus on \(K_l\times K_l\) the two vectors agree, by upper times lower elimination separately in each block. On \(K_{b_0}\times K_{b_0}\) their values are the trace law at \(Z,Z\). Project to this right law. The \(K_l\)-values persist: division of the upper entry by the lower-right entry costs \(l+b_0>c\) in the integral chart for the cross terms, and in the half-integral chart the upper and diagonal bounds sum to \(c+1\). Equivalently, in the even integral chart the extra phase relative to the linear trace depends only on the class modulo \(K_{b_0}\). Lower-block invariance persists by normalization. For \(Q=Q_0+Q_1Z\) with \(Q_0\) a unit and \(Q_1\) integral, both vectors have the same scalar \(\omega(\pm Q_0)\) at the repeated diagonal \(\diag(\pm Q,\pm Q)\), since the rest is integral lower unipotent. The projection preserves this law as \(Q\) centralizes \(Z\).

We now use \eqref{calc:275a} with \(h=c\) there, test companion \(Z'\), \(Q\) from the difference of \(X^2\) and its polynomial divided by \(\nu\). Its constant is a unit and its linear coefficient is integral. Indeed the normalized test has norm valuation one in the nonintegral chart, and in the integral chart is invertible, including for a dominating scalar translate. Allow the same two middle-digit variations for even integral \(c\). All algebraic identities in the translation and two cuts use only \(Ze_1=e_2,\ Z'=Z+QH\) at the indicated precision and the just-proved laws. In particular the direct representatives are in \(K_l\). In the dual elimination the final lower block fixes the two vectors, and each diagonal block is congruent to \(-(1+Q_1H)^{-1}Q^{-1}\) modulo \(P^l\). Remove the common upper factor on the left and the repeated lower triangular scalar on the right. The remaining two values agree on \(K_l\times K_l\). The direct integral is nonzero when \(l=b_0\); in the other case the two-digit average of \eqref{calc:275a} still selects the identity cell since \(Ze_1=e_2\). The functional equations therefore give equality with the reference, with identical transports by the common centre. Multiplicativity proves \eqref{eq:calculation-124}.

\proofstep{1}{The exact endpoint \(t=m\)}\hypertarget{proofstep:6136443}{} It remains to treat the endpoint \(t=m\).  The compact identity \eqref{eq:calculation-124} holds here too. Now \(c=m,\ l=b_0=a,\ w=m/2\). Every lower off-diagonal block in \(P^0\) still has physical grade at least \(2m+\delta\). The lower entries used in \(K_l\) have positive order. Thus the only additional law needed at physical grade \(2m\) is for the \emph{repeated} lower unipotent with entry \(r\in\OO_F\) in both diagonal blocks. Its ordinary phase in the original basis is
\begin{equation*}
\fitmath{.987\linewidth}{\psi_F\big(r\varpi^{m-2a}(-2Nz+\varpi B_0)\big)=1 .}
\end{equation*}
Here \(B(Z)=B_0+B_1Z\) as in \eqref{calc:254a}, \(v_F B_0\ge1\) since \(\delta>0\), and \(m-2a=-1\). This is the only point of the compact endpoint needing the dyadic hypothesis. The proof above therefore gives \eqref{eq:calculation-124}.

For the split family Proposition~\ref{calc:255aj}, the arithmetic identity at \(t=m\) follows from the unequal-depth comparison below. Indeed \(m>m/2\), so Proposition~\ref{calc:255bc} and Proposition~\ref{calc:255bd} give identical quotients by the square of the minimizing quadratic factor. The denominators agree by Propositions~\ref{calc:303b}--\ref{calc:303e}. Thus the compact formula just proved gives \eqref{eq:calculation-124} on the arithmetic side too. Only the rescaled compact vector above enters Proposition~\ref{calcs:E4.46}, and Proposition~\ref{calcs:E4.47} determines the arithmetic coefficients independently.
\end{proof}

\begin{lemma}[The equal-depth ratio outside the minimum]\label{calcs:E4.40}\label{calc:255aw}
Retain the type and companion coordinates of \eqref{calc:254a}, \eqref{calc:262a} and Proposition~\ref{calc:255as}. Let the quadratic test have Swan \(m=2a-1\), and suppose its polynomial difference has \(0\le v<a\) and \(2v<\delta\). With the polynomial arguments \(X,M,Q,Q'\) specified below, the exact signed ratio is
\begin{equation}\label{eq:calculation-125}
\fitmath{.86\linewidth}{{\displaystyle
 \frac{w_F(\Pi\times(\tau')^\vee)}{w_F(\tau_0\times(\tau')^\vee)^2}
  =\psi_a(2\varpi B_1)\,
     \lambda_D(\varpi^{-m}X)^{-1}\,
     \chi_E(\varpi^{-m}Q)^2\,
     \Lambda'(-M/Q'^2).}}
\end{equation}
For \(u\ge m\), the hypotheses include every nonmaximizing quadratic polynomial.
\end{lemma}
\begin{proof}
Use the normalized uniformizer
\(z'=\varpi^a\gamma'\). As in \eqref{calc:270a} write
\begin{equation*}
\fitmath{.987\linewidth}{f_{z'}(W)=f_z(W)-\varpi Q(W),\qquad Q(W)=Q_0+Q_1W,
 \qquad v=v_E Q(z).}
\end{equation*}
For \(u\ge m\) the stated bounds on \(v\) hold for every
nonmaximizing polynomial by \eqref{calc:247a}.
Put \(l=a-v,\ d=m-v,\ b_0=\lceil j/2\rceil\), so \(d\ge j\).
We use \(Z,Z'\) for the two companion matrices, \(H=\varpi e_{12}\),
\(Q=Q(Z),\ Q'=Q(Z')\), and \(\kappa(R)=\psi_a(\tr(HR))\).
Then \(Z'=Z+QH,\ Q'=Q(1+Q_1H),\ C=Q'-Q=Q Q_1H\).
We use the same symbols for field elements and their multiplication matrices.
Keep \(A=A(Z),B=B(Z)\) and put
\(X=y-Q(b),\qquad M=-Q'^2+A(Z')+Q' B(Z').\)
Both \(v_D X\) and \(v_{F[z']}M\) are \(2v\). In particular \(M\)
translates the period-two chain by \(2v\).
We use the choice of representative of \eqref{calc:270a}. Here \(\tau_0,\chi_E\) are the recursive test and its label.
The pair Swan is \(2m+2d\) by \eqref{calc:248a}.

\proofstep{1}{The angular integral}\hypertarget{proofstep:6140106}{}  Write \(P^r=\frP_2^r,\ K_r=1+P^r\).
The character \(\theta(e)=\chi_E(e)/\Lambda'(M_e)\) on \(U_E^l\)
uses the inclusion \(M_e\in F[z']^\times K_a\) from \eqref{calc:270a}.
Choose \(Q\) modulo \(\pp_E^a\) so that
\(-Q/(\varpi^{a-1}z)\) is ordinary for \(\theta\) on
\(U_E^{\lfloor d/2\rfloor+1}\). The choice and quadratic calculation
in \eqref{calc:270a}--\eqref{calc:270d} require only \(v<a\) and \(b_0\le\lceil d/2\rceil\),
which hold here. Indeed the change in companion has grade at least
\(a+1\) and preserves the test and \(\theta\). On \(U_E^a\)
the coefficient is already correct, so trace duality permits the
adjustment in \(\pp_E^{1-a}\). For unitary data put
\begin{equation*}
\fitmath{.987\linewidth}{I=\int_{U_E^{\max(l,b_0)}}\theta(e)\kappa(QM_e)\,d^\times e .}
\end{equation*}
An extension to all units gives the same integral since the ordinary
subgroup cuts it back to \(U_E^{\lceil d/2\rceil}\). Thus \(I\ne0\)
by the Tate factor. In particular the quadratic pair square is exactly
\eqref{calc:270d} with this \(I\).

\proofstep{2}{Translation and support}\hypertarget{proofstep:6141199}{}  As in \eqref{calc:270a} replace the weighted source
of \eqref{calc:262a} by
\begin{equation*}
\fitmath{.987\linewidth}{W_Q(g)=\operatorname{avg}_{R\in P^{a+v}}
                   \kappa(-R)W(g n_+(Q+R)).}
\end{equation*}
The upper, diagonal and lower laws of \eqref{eq:calculation-122} hold with the upper
argument of grade \(a+v\), both diagonals of grade \(a\), and the
lower argument \(D'\in P^l\). In particular the lower law is
\(\psi_a\tr((AH+QBH-QHQ)D').\)
Indeed its physical grade before translation is
\(\delta+2l>m\). In \eqref{calc:267b} the diagonal changes have grade \(v+l=a\),
and all products of two changes are invisible against the positive
coefficient grades. The lower-factor error is in \(P^{2l+v}\),
which is invisible against \(AH\in P^{\delta+1}\).
The first upper change \(-QD'Q\) is in \(P^{a+v}\),
and the remaining upper errors are in \(P^{2a+v}\).
The averaging coset is preserved bijectively as in \eqref{calc:270a}.

On the direct side the upper law cuts the last row to
\(e_2^t+e_2^tP^l\). On the dual side the first-row lower law gives
\(C'\in C+P^{a+v}e_{22}\) as in \eqref{calc:270a}, since \(H e_1=0\).
Here \(C'\in P^{2v}\). In the general lower test of \eqref{calc:275a}
put \(p=1+C'D'\). Both right diagonal changes have grade at least
\(2v+l=a+v\) and \(p C'-C'\in P^{4v+l}e_{22}\).
Thus the right laws apply. We use \(D'p^{-1}\) as free variable,
retaining it exactly in the left upper block. Its difference from
\(D'\) is in \(P^{2l+2v}=P^{2a}\). Replacing \(C'\) by \(C\)
in all remaining coefficients costs at least
\(a+v+l+1=2a+1\) against the trace. As in Proposition~\ref{calcs:E4.36}, the coefficient is
\(g^{-1}H+Q'HQ'+[Z,C]-AH-Q'BH=(g^{-1}-M)H .\)
Hence \(g^{-1}e_1-Me_1\in P^{a+v}e_1\), or
\((gM)^{-1}e_1-e_1\in P^l e_1\).
The test upper character on \(K_{a+v}\) now cuts the two domains
to \(N_2K_l\) and \(N_2K_l M^{-1}\), respectively, as in \eqref{calc:275a}.
This uses \(l+a+v=2a\), and \(M\) normalizes the chain and commutes
with \(Z'\).

For \(g\in K_l\) the direct source is
\(\kappa(gQ)W(\diag(g,1))\).
By the fixed-last-row argument of \eqref{calc:262a} its supported representatives
modulo \(N_2\) are \(M_e k\), \(e\in U_E^{\max(l,b_0)},\ k\in K_a\).
In fact the last row of \(M_e\) congruent to that of one at grade
\(l\) forces \(e\in U_E^l\). The diagonal laws cancel all \(k\)
dependence, leaving \(I\) up to positive volume.

\proofstep{3}{The dual insertion}\hypertarget{proofstep:6143656}{}  Set
\begin{equation*}
\fitmath{.987\linewidth}{L=B_1-Q_1,\quad U=1+LH,\quad
 E_0=B-Q+(A_1+L B)H,\qquad V_-=1-Q_1H .}
\end{equation*}
In particular \(U-1,V_--1,E_0\in P^v\).
The exact multiplication identity of Proposition~\ref{calcs:E4.36} applies without a
unit assumption on \(X\):
\begin{equation*}
\fitmath{.987\linewidth}{M_X^D=\begin{pmatrix}-Q&AU\\V_-&E_0\end{pmatrix},
 \qquad
 N_0=P(M^{-1})n_+(Q')M_X^D
       =\begin{pmatrix}V_-&E_0\\0&U\end{pmatrix}.}
\end{equation*}
Take \(g=h M^{-1}, h\in K_l\), and \(C'=C+C_1\).
Insert \(M_X^D\) at cost \(\lambda_D(X)^{-1}\) by its even valuation.
The new argument is
\begin{equation*}
\fitmath{.987\linewidth}{\diag(1,h)N_0(1+Y),\qquad
 1+Y=(M_X^D)^{-1}n_+(C_1+R)M_X^D.}
\end{equation*}
One has
\begin{equation*}
\fitmath{.987\linewidth}{Y\in\begin{pmatrix}P^a&P^{a+v}\\ P^l&P^a\end{pmatrix}.}
\end{equation*}
Indeed \(M_X^D\) has block grades at least
\(\left(\begin{smallmatrix}v&2v\\0&v\end{smallmatrix}\right)\)
and its inverse at least
\(\left(\begin{smallmatrix}-v&0\\-2v&-v\end{smallmatrix}\right)\),
the latter also immediate from \(N_0\).

Put \(x=U^{-1}hU\in K_l\). Removing the left upper unipotent leaves
\(\diag(1,x)(1+Y)\). Upper-diagonal-lower elimination
of \(1+Y\) gives
\begin{equation*}
\fitmath{.987\linewidth}{W(\diag(1,x)(1+Y))
   =W(\diag(1,x))\psi_a\tr(bY).}
\end{equation*}
For the upper factor use the left law, since moving past \(x\)
costs grade \(a+v+l=2a\). The two diagonal factors and lower
factor use the original ordinary right laws. Their nonlinear errors
have grades at least \(2a,2a,a+l\), respectively, invisible against
\(Z,Z+BH,AH\). The phase is therefore \(\kappa(C_1+R)=\kappa(R)\)
by cyclicity and commutation with \(b\), cancelling the weight.
The removed left upper unipotent contributes
\(\psi_a(\varpi(B_1-2Q_1))\,\kappa(E_0 x^{-1}).\)
By fixed-first-vector support in \eqref{calc:262a} take
\(x=M_e k,\ e\in U_E^{\max(l,b_0)},\ k\in K_a\) modulo \(N_2\).
The group \(U\) normalizes \(N_2\) and \(K_l\) by conjugation, so
the quotient cells again have constant measure. The \(k\)-phase of
the source including the upper term has coefficient
\(Z+BH-H E_0=U^{-1}Z'U .\)
For this, use \(a+l+v=2a\) to discard \(M_e^{-1}-1\)
against \(H E_0(k-1)\). The identity is the lower diagonal block
of \(N_0 b N_0^{-1}\), since \(H V_-^{-1}=H\).
It cancels exactly the test phase on \(UkU^{-1}\).

\proofstep{4}{Cancellation of the endpoint phases}\hypertarget{proofstep:6146141}{}  Abbreviate \(M_e=e=r+sZ\).
The test at \(UeU^{-1}M^{-1}\) gives
\(\Lambda'(M)\Lambda'(UeU^{-1})^{-1}\), where
\(UeU^{-1}e^{-1}\in K_a\) since \(v+l=a\).
The original quartic value on the second diagonal at \(e\) is
\(\chi_E(e)\kappa(B(e-1))\) by the recursive character of \eqref{calc:262a}.
The correction from \((A_1+LB)H\) in the upper phase cancels the
ordinary test commutator. Explicitly,
\begin{equation*}
\fitmath{.987\linewidth}{\begin{aligned}
 \tr\big(H(A_1+LB)H e^{-1}\big)
      &=\varpi^2 L B_1(e^{-1})_{21},\\
 \tr\big(Z'(UeU^{-1}e^{-1}-1)\big)
      &=-\varpi^2 Ls\,(e^{-1}(Q_0+B_1Z))_{21}.
 \end{aligned}}
\end{equation*}
Their difference is
\(\varpi^2 Ls[B_1(r-1)-Q_0s]/N_{E/F}(e)\),
trivial under \(\psi_a\). Indeed \(v_F L\ge\lfloor v/2\rfloor\),
\(v_F Q_0,v_F B_1\ge\lceil v/2\rceil\) by \(v_E B\ge v+1\),
and \(v_F s,v_F(r-1)\ge\lfloor l/2\rfloor\).
Thus the ground order is at least \(2+v+2\lfloor l/2\rfloor\ge a+1\).

Finally
\(\kappa(B(e^{-1}+e-2))=1\) by
\(v_E(B/(\varpi^{a-1}z))\ge1-j,\ 2b_0\ge j\).
The remaining variable phase is \(\theta(e)\kappa(-Qe^{-1})\).
Inversion yields \(\overline I\).
The two constant contributions give
\(\psi_a(\varpi(B_1-2Q_1))\kappa(B)=\psi_a(2\varpi(B_1-Q_1))\).
After the central and additive transports and JPSS sign of \eqref{calc:262a},
the quartic root is
\begin{equation*}
\fitmath{.987\linewidth}{\lambda_D(\varpi^{-m}X)^{-1}\Lambda'(-\varpi^{-2m}M)\,
        \psi_a(2\varpi(B_1-Q_1))\overline I/I .}
\end{equation*}
Division by \eqref{calc:270d} proves \eqref{eq:calculation-125}, and unramified variation removes
the unitary restriction.
\end{proof}

\subsection{Comparison at the conjugate height and at equal Swan conductor}

\begin{proposition}[Signed comparison below the conjugate height]\label{calcs:E4.41}\label{calc:255ax}
Under Proposition~\ref{calc:255af}, Corollary~\ref{calc:255ag} assume \(m\le u<2L_0,\ L_0=m-2i\).
Write \(j=(u+1)/2\). In addition to the minimizing tests, every
quadratic test \(T'\) of Swan \(m\) satisfying
\(S(T,T')=m+d,\qquad j\le d<L_0\)
matches with its individual sign. This gives the full comparison in
the range \(2i<v<\delta/2\) of Lemma~\ref{calc:255aw}.
\end{proposition}
\begin{proof}
\proofstep{1}{Choice of the test coefficient}\hypertarget{proofstep:6148315}{}  By the two-height argument
of Proposition~\ref{calc:255o} the near character is unique and
\(T'=\Ind_{P/F}\chi'\) with
\(\chi'=\chi\lambda^{-1}\), \(\Sw_P\lambda=d\).
Choose a raw midpoint \(p_1\) of \(\lambda\) for
\(\psi_P=\psi_F\Tr_{P/F}\). Put
\(\gamma'=\gamma-p_1,\qquad z'=\varpi^a\gamma',\qquad v=m-d.\)
Thus \(v_P(z'-z)=1+v-i>1+i\), and
\(v_P Q(z)=v\) for \(Q=(f_z-f_{z'})/\varpi\), by the two
distances from \(z\) to \(z',z'^\sigma\).
The compact test is exactly \(\chi'\Delta'\) at \(\gamma'\),
where \(\Delta'=\Delta\circ q\) and \(q(r+s z')=r+s z\).
Indeed the proof of Lemma~\ref{calc:255ac} up through the rank-two converse
only uses \(v\ge2i+1,\ d\le 2(a-i)-2\), both true here.
In particular the relative product error of \(q\) has grade
at least \(v\), and \(\Delta\) kills \(U_P^v\).

It matters that this particular \(Q\) is already the ordinary
choice in Lemma~\ref{calcs:E4.40}. Put
\(n=\lfloor d/2\rfloor+1=a-\lfloor v/2\rfloor\), and write
\(x=r+s z\in\pp_P^n,\ x'=r+s z'\).
Then \(x'-x=s(z'-z)\) has grade at least \(n+v-i\ge a\)
and \(M_{x'}-M_x=sQH\in P^{n+v}\).
Here \(P^k\) denotes the matrix ideal of the preceding calculation.
Using \(\Delta'(1+x')=\Delta(1+x)\), the raw law of \(\chi'\)
at \(\gamma'\), the ordinary coefficient \(p_1\) of \(\lambda\)
and the test matrix law gives
\begin{equation*}
\fitmath{.987\linewidth}{\theta(1+x)=\psi_a\!\left(
 \Tr_{P/F}\!\left((z-z')x-
                       \frac{z's(z'-z)}{1+x}\right)
       +s\tr\!\left(Z'QH(1+M_{x'})^{-1}\right)
                     \right).}
\end{equation*}
The denominators can be omitted, since the field error has order
at least \(2n+v-i+1\ge m+2-i\) and the matrix error has grade at
least \(2n+v+1\ge m+2\). The remaining expression inside
\(\psi_a\) is exactly
\begin{equation*}
\fitmath{.987\linewidth}{\tr(Z M_x-Z'M_{x'}+sZ'QH)
     =\tr((Z-Z')M_x)=-\tr(HQM_x).}
\end{equation*}
This proves the required ordinary choice even at \(d=j\).

\proofstep{2}{The two upper scalar factors}\hypertarget{proofstep:6150424}{}  Put
\begin{equation*}
\fitmath{.987\linewidth}{\mu_1=\lambda,\quad \mu_2=\chi/\chi'^\sigma,\quad
 p_2=\gamma-\gamma'^\sigma,\quad V=\beta-\gamma,\qquad
 H_r=N_D(1+V/p_r)\quad(r=1,2).}
\end{equation*}
Here \(N_D=N_{D/P}\).
The character \(\mu_2\) has height \(L_0\) and true raw midpoint
\(p_2\). Indeed \(\chi/\chi^\sigma\) is ordinary at
\(\gamma-\gamma^\sigma\) on \(U_P^{a-i}\) by Proposition~\ref{calc:255r}:
the conjugate quotient of a unit of this depth is in \(U_P^a\),
and dropping its denominator costs order at least
\(2(a-i)+i-m=1-i\) against the raw trace. Also \(\lambda^\sigma\)
is ordinary there since \(d\le2(a-i)-2\).

Both heights exceed \(u/2\). Divide the arithmetic root by
\(w_F(T\otimes(T')^\vee)^2\). Induction and \eqref{calc:265b} with the same
raw rescaling as Lemma~\ref{calc:255v} give exactly
\begin{equation*}
\fitmath{.987\linewidth}{\psi_F(2\Tr_{D/F}V)\,
 \xi_{\rm corr}(t)^{-1}\,
                  \mu_1(H_1)^{-1}\mu_2(H_2)^{-1},\qquad
 t=(p_1+V)(p_2+V)=\varpi^{-m}X .}
\end{equation*}
Indeed each high scalar factor after division supplies
\(\xi_{\rm corr}(p_r+V)^{-1}\mu_r(H_r)^{-1} \psi_F(\Tr_{D/F}V)\). The induction constants
cancel, and the squared rank-two pair theorem identifies the
denominator on the two sides.

By \eqref{eq:calculation-113} the factors involving \(\chi,\chi'\) simplify to
\begin{equation*}
\fitmath{.987\linewidth}{\chi(N_D t)\mu_1(H_1)^{-1}\mu_2(H_2)^{-1}
       =\chi(\varpi^{-m}Q)^2\,\chi'(H_1H_2^\sigma),
 \qquad H_1H_2^\sigma=
     \frac{f_\beta(\gamma')}{f_\gamma(\gamma')^2}=-M/Q'^2 .}
\end{equation*}
Here \(p_1p_2=f_{\gamma'}(\gamma)=-\varpi^{-m}Q\), so the
ground sign disappears on squaring.
Using the auxiliary \(L\) and \(\ell\) of \eqref{calc:254a}, the remaining
norm is
\begin{equation*}
\fitmath{.987\linewidth}{N_L(\ell^{-1}t)
    =(\varpi^{-m}Q)^2\big(1-B/Q-A/Q^2\big).}
\end{equation*}
The parenthesis agrees with \(q(-M/Q'^2)\) modulo \(U_P^v\)
because \(q\) fixes the affine evaluations of \(A,B,Q\) in
the respective coordinates, preserves valuations, and has
relative product error at least \(v\). Both normalized
expressions are units since \(2v<\delta\).
Thus the \(\Delta\)-factor contributes exactly
\(\Delta(\varpi^{-m}Q)^2\Delta'(-M/Q'^2)\).
Finally \(\Tr_{D/F}V=\varpi^{1-a}B_1\) by
\eqref{calc:254a}. This gives \eqref{eq:calculation-125} term by term.
The already matched conductors and unramified variation give
the full local factors throughout this interval.
\end{proof}

\begin{proposition}[Equal-Swan tests from the inducing field]\label{calcs:E4.43}\label{calc:255az}
Keep \(m\le u<2L_0,\ L_0=m-2i\) and the split classes of Proposition~\ref{calc:255aj}.
Suppose \(T'=\Ind_{P/F}\chi'\) is irreducible of Swan
\(m\), with \(S(T,T')\ge m+L_0\). Together with Proposition~\ref{calc:255ax} and the minimum this proves the signed comparison for
all tests of this Swan induced from \(P\).
\end{proposition}
\begin{proof}
\proofstep{1}{Simultaneous raw midpoints}\hypertarget{proofstep:6153447}{}  We may choose a true raw midpoint
\(\gamma\) of \(\chi\) as the compact coefficient. To see this,
start with an actual presentation at \(\gamma_0\) oriented by
\eqref{calc:259d}, so \(v_P(\gamma-\gamma_0)\ge1-a-i\). On \(P\) put
\begin{equation*}
\fitmath{.987\linewidth}{C_0=(\gamma-\gamma_0)/(\gamma_0^\sigma-\gamma_0),\qquad
 n=1+C_0(\sigma-1).}
\end{equation*}
Then \(v_PC_0\ge a-2i\) and \(n-1\) has chain grade at least
\(a-i>i\). For every nonzero \(x\in P\),
\begin{equation*}
\fitmath{.987\linewidth}{nM_xn^{-1}-M_{n(x)}
       =M_{C_0(x^\sigma-x)}(\sigma n^{-1}-1)
                  \in\frP_2^{v_Px+a}.}
\end{equation*}
Thus \(n\) preserves \(P^\times K_a\), by the bijectivity of \(n\)
on \(P\) and normalization of \(K_a\). At \(x=\gamma_0\) the
difference has grade \(1-a\), giving precisely the ordinary
character at \(\gamma\). We apply Proposition~\ref{calcs:E4.26} to compute the same classes
in this presentation, with \(P\subset D\) and relative coefficient
chosen by the marked inverse. The identical argument applies to
the test \(T'\), whose inducing character also has height \(m-i\).
Here \eqref{calc:259d} applies to this inducing field since \(m>4i\);
any other inducing field of break at most \(i\) would give a
conjugate ratio of height at most \(i\) on restriction to \(P\),
whereas the ratio has height \(L_0>i\).

Put \(\mu_1=\chi/\chi',\ \mu_2=\chi/\chi'^\sigma\). Their heights
are equal, say \(c\), with \(L_0\le c\le m-i\). In fact they sum
to \(S(T,T')-2i\ge2L_0\), and \(\mu_1/\mu_2^\sigma\) has height
\(L_0\). Choose a true raw midpoint \(p_1\) of \(\mu_1\) and put
\begin{equation*}
\fitmath{.987\linewidth}{\gamma'=\gamma-p_1,\quad p_2=\gamma-\gamma'^\sigma,\quad
 w=m-i-c,\quad 0\le w\le i .}
\end{equation*}
Then \(\gamma'\) is a true raw midpoint of \(\chi'\) by restriction
to \(U_P^{a-\lfloor i/2\rfloor}\). The coefficient \(p_2\)
is a true raw midpoint of \(\mu_2\) because \(\chi/\chi^\sigma\)
is ordinary at \(\gamma-\gamma^\sigma\) on \(U_P^{a-i}\) and
\(\lfloor c/2\rfloor+1\ge a-i\). Put \(z'=\varpi^a\gamma'\).
Both distances from \(z\) to \(z',z'^\sigma\) have order \(1+w\).
Consequently the compact notation is \(v=2w,\ d=m-2w\), with
\(v<a,\ 2v<\delta\).

\proofstep{2}{Transporting the label restriction}\hypertarget{proofstep:6155702}{}  Denote the
compact labels by \(\chi_E=\chi\Delta\) and
\(\chi_E'=\chi'\Delta'\). Let \(q(r+s z')=r+s z\), a filtered
linear isometry, and set \(t_0=2(i-w)+1\). Then
\begin{equation}\label{eq:calculation-126}
\fitmath{.86\linewidth}{\Delta'(x')=\Delta(q(x')),\qquad x'\in U_P^{t_0}.}
\end{equation}
Both characters kill \(U_P^{2i+1}\) by Lemma~\ref{calc:255ad}, proving this if
\(w=0\). Otherwise take \(C\in F\) of order \(-b<0\) with
\(m-2b\ge t_0\), so \(b\le a-i+w-1\), or take \(C=0,b=0\).
Let \(\nu\) be a scalar character of height \(b\) with ordinary
coefficient \(C\), trivial for \(C=0\), and put
\(\nu_P=\nu\circ N_{P/F}\).
For both arithmetic twists \(\chi\nu_P,\chi'\nu_P\) the raw
coefficients \(\gamma+C,\gamma'+C\) are ordinary on \(U_P^A\), with
\(A=\max(a-\lfloor i/2\rfloor,b+1),\qquad B=2a-i-A .\)
Indeed the norm increment has trace term of ground order at least
\(\lfloor(A+i+1)/2\rfloor>b/2\) and norm term of order at least
\(A>b\). Both raw coefficients have order \(-m\). The residual
Tate shells centred there have grade \(B\) as in Lemma~\ref{calc:255ac}, and
\begin{equation*}
\fitmath{.987\linewidth}{B\ge\min(a-\lceil i/2\rceil,a-w)
      \ \ge\ a-\lfloor(i+w)/2\rfloor=\lfloor c/2\rfloor+1}
\end{equation*}
since \(1\le w\le i\). Thus in the ratio of the two Tate sums
the residual multiplier
\(\mu_1(1+x)\psi_P(-p_1 x)\) is one throughout. In the new-to-old
direction their ratio is
\begin{equation*}
\fitmath{.987\linewidth}{\psi_P(-p_1)
  \frac{\chi(\gamma+C)\nu_P(\gamma+C)}
       {\chi'(\gamma'+C)\nu_P(\gamma'+C)} .}
\end{equation*}
The induction constant cancels. By the signed local rank-two
theorem the same ratio follows from the lower compact standard
formula, which replaces \(\chi,\chi'\) by \(\chi_E,\chi_E'\)
in this expression. This gives \(\Delta'(\gamma'+C)=\Delta(\gamma+C)\).
Dividing by \(C=0\) gives
\(\Delta'(1+C/\gamma')=\Delta(1+C/\gamma)\). This last equality
also holds for integral \(C\) by Lemma~\ref{calcs:E4.20}.

The relative product error of \(q\) has grade at least \(2w\):
on \(r+s z', r'+s'z'\) the error is
\(ss'(z-z')(z-z'^\sigma)\). It follows in particular that
\(q(C/\gamma')-C/\gamma\) has order at least \(t_0+2w=2i+1\)
when \(v_P(C/\gamma')\ge t_0\).
Every \(x'\in U_P^{t_0}\) is \(A_0(1+C/\gamma')\) with \(A_0\)
a ground unit and \(v_P(C/\gamma')\ge t_0\), by opposite parities.
The two \(\Delta\)'s agree on ground scalars. This proves \eqref{eq:calculation-126}.

\proofstep{3}{Matching angular and scalar factors}\hypertarget{proofstep:6158213}{}  The angular calculation of Proposition~\ref{calcs:E4.41} uses \eqref{eq:calculation-126}
only at \(1+x'\) of grade \(n=\lfloor d/2\rfloor+1=a-w\ge t_0\).
Here \(s(z'-z)\) for \(x=r+s z\) has grade at least \(n+w=a\),
and the discarded field denominator costs at least
\(2n+w+1\ge m+2-i\), the matrix denominator at least
\(2n+2w+1=m+2\). Thus \(Q\) is again the ordinary choice.
In the two upper scalar formulas both heights are \(c>u/2\)
and both midpoints are true. Their calculation requires \eqref{eq:calculation-126}
only at \(-M/Q'^2\), whose increment has grade at least
\((\delta+1)/2-2w\ge t_0\), since \(v_PB(z')\ge(\delta+1)/2\)
and \(v_PA(z')=\delta\). The two terms \(B/Q,A/Q^2\) have
the same lower bound, so the relative product error of \(q\)
costs at least \(t_0+2w=2i+1\) there as well. The remaining
norm identities are exact as before. This proves the individual
signed factors, including \(c=L_0\) and \(c=m-i\).
\end{proof}

\begin{proposition}[Equal-Swan tests from the quadratic companion]\label{calcs:E4.45}\label{calc:255bb}
In the split family Proposition~\ref{calc:255aj}, let \(P'\) be the ramified quadratic companion of \(P\) in its compositum with the unramified quadratic extension of \(F\). The individual signed comparison holds for every irreducible test \(\Ind_{P'/F}\chi'\) of Swan \(m\).
\end{proposition}
\begin{proof}
In the same split family let \(F_2/F\) be unramified quadratic
and \(P'\) the third quadratic field in \(B=PF_2\).
We prove signed agreement for every irreducible
\(T'=\Ind_{P'/F}\chi'\) of Swan \(m\). Write
\(\tau,\tau'\) for the involutions fixing \(P,P'\), respectively,
and \(\sigma=\tau\tau'\) for the involution fixing \(F_2\).
Set
\begin{equation*}
\fitmath{.987\linewidth}{\mu=(\chi\circ N_{B/P})/(\chi'\circ N_{B/P'}),\qquad
 c=\Sw_B\mu,\qquad w=m-i-c.}
\end{equation*}
Both quadratic fields have break \(i\). The character
\(\mu/\mu^\tau\) is the unramified pullback of
\(\chi'^\sigma/\chi'\), of height \(L_0\), so
\(L_0\le c\le m-i,\ 0\le w\le i\).

\proofstep{1}{Simultaneous choice of raw coefficients}\hypertarget{proofstep:6160300}{}  Take true raw
midpoints \(c_1\in P,c_2\in P',p\in B\) for
\(\chi,\chi',\mu\), respectively, always with the trace additive
characters. Unramified quadratic norm pullback preserves ordinary
midpoints, since the quadratic norm of an ordinary increment
has order above the original height. With
\(A=a-\lfloor i/2\rfloor,\ n_c=\lfloor c/2\rfloor+1\le A\),
the error \(h=p-(c_1-c_2)\) therefore has order
at least \(1-i-A\). Also
\(h-h^\tau\in\pp_B^{1-i-n_c}.\)
Indeed on \(U_B^{n_c}\) the quotient \(\mu/\mu^\tau\)
has ordinary coefficient \(p-p^\tau\) and also \(c_2^\sigma-c_2\),
since \(n_c\ge a-i\) and the conjugate quotient of the second
inducing character is ordinary there by the preceding proof.
As \(B/P\) is unramified we may choose \(h_0\in P\) congruent to
\(h\) modulo \(\pp_B^{1-i-n_c}\), by successive lifting
of fixed residues. Then
\(\gamma=c_1+h_0,\qquad \gamma'=c_2,\qquad p_0=\gamma-\gamma'\)
are still true raw midpoints of \(\chi,\chi',\mu\), respectively.
We use the compact presentations at \(\gamma,\gamma'\) as
in the common-field proof, using Proposition~\ref{calc:255aj} for the source.
Both distances of \(z=\varpi^a\gamma\) to
\(z'=\varpi^a\gamma'\) and \(z'^\tau\) have order \(1+w\).
Thus \(v=2w,\ d=m-2w\) in the compact formula.

\proofstep{2}{Descent of the label restriction}\hypertarget{proofstep:6161631}{}  We use Proposition~\ref{calcs:A1.1}. Over \(F_2\) the two quadratic parameters have the
same inducing field \(B\), and the compact field labels on
principal units are the norm pullbacks at these same coefficients.
Consequently their label quotients on principal units are
\(\Delta\circ N_{B/P}\) and \(\Delta'\circ N_{B/P'}\).
The common-field calculation \eqref{eq:calculation-126} over \(F_2\) applies since
the two Mackey ratios are \(\mu,\mu^\tau\), both of height \(c\),
with true midpoints \(p_0,p_0^\tau\).
Extend \(q(r+s z')=r+s z\) to the \(F_2\)-linear map \(q_2\)
on \(B\). With \(t_0=2(i-w)+1\) this gives
\begin{equation*}
\fitmath{.987\linewidth}{\Delta'(N_{B/P'}x)=\Delta(N_{B/P}(q_2 x)),
                         \qquad x\in U_B^{t_0}.}
\end{equation*}
Here \(q_2\tau'=\tau q_2\). Its product error on the two
increments \(x-1,x^{\tau'}-1\) has grade at least
\(2w+2t_0\ge2i+1\), by the same affine calculation.
As \(\Delta\) kills this error, the right side equals
\(\Delta(q(N_{B/P'}x))\). The unramified norm maps
\(U_B^{t_0}\) onto \(U_{P'}^{t_0}\), by residue trace
surjectivity on successive grades. This proves
\begin{equation*}
\fitmath{.987\linewidth}{\Delta'(x')=\Delta(q x')\quad(x'\in U_{P'}^{t_0}).}
\end{equation*}
The comparison of \(q(-M/Q'^2)\) with
\(1-B(z)/Q-A(z)/Q^2\) now follows as in the common-field proof.

\proofstep{3}{Descent of the angular choice}\hypertarget{proofstep:6163073}{}  Put \(n=a-w\).
We use subscript \(2\) for the compact types over \(F_2\), with the
trace additive character. For \(x\in U_B^n\) let \(X\) be its
multiplication matrix in the basis \(1,z\) over \(F_2\).
Entrywise unramified conjugation, denoted by a bar, sends
\(X\) to multiplication by \(x^\tau\), so \(X\overline X\)
is the ground multiplier of \(N_{B/P}x\). We claim
\begin{equation*}
\fitmath{.987\linewidth}{\Lambda'_2(X)=\Lambda'(X\overline X).}
\end{equation*}
Write \(X=X'(1+Y)\), with \(X'\) the corresponding multiplier
in the test basis at \(z'\), so \(Y\in P^a\) over \(F_2\)
because \(n+v\ge a\). The field part is a principal unit,
giving \(\Lambda'_2(X')=\Lambda'(X'\overline{X'})\)
by unramified lifting. The ordinary matrix part of
\(X\overline X\) is
\((1+\overline{X'}^{-1}Y\overline{X'})(1+\overline Y)\).
The cross term is invisible and conjugation by
\(\overline{X'}\) preserves the trace against \(Z'\).
The remaining ordinary phase is precisely that of \(Y\) for
the trace additive character over \(F_2\), proving the claim.
The source quadratic field label descends directly by norm.
Hence \(\theta_2(x)=\theta(N_{B/P}x)\) in the notation of the
compact angular integral. By the common-field calculation over
\(F_2\), \(\theta_2(x)=\kappa_2(-Q(X-1))\).
This equals \(\kappa(-Q(X\overline X-1))\), since the omitted
product has grade at least \(2n\) and \(2n+v+1=m+2\).
Surjectivity of \(N_{B/P}\) on \(U_B^n\) proves the required
ordinary choice over \(F\).

\proofstep{4}{Arithmetic quotient by the marked pair}\hypertarget{proofstep:6164596}{}  Put \(K=DB\), \(V=\beta-\gamma\),
and \(H=N_{K/B}(1+V/p_0)\).
After division by the squared marked pair, induction gives
exactly \(w_B(R|_{W_B}\,\mu)/w_B(\mu)^2\), using the trace
character. Indeed \(T'^\vee|_{W_P}\) is induced from \(B/P\)
and the virtual dimensions cancel at both steps. The unramified
lifting theorem over \(P\) gives the field label
\(\xi_{\rm corr}\circ N_{K/D}\) times the unramified sign at
the same relative coefficient. The upper scalar factor \eqref{calc:265b}
uses this label at \(\beta-\gamma'=p_0+V\), whose \(K\)-order
\(-2(c+i)\) is even since \(c\ge L_0>u/2\). Thus the ratio is
\begin{equation*}
\fitmath{.987\linewidth}{\psi_F(2\Tr_{D/F}V)\,
         \xi_{\rm corr}(t)^{-1}\mu(H)^{-1},
 \qquad t=N_{K/D}(\beta-\gamma')=\varpi^{-m}X .}
\end{equation*}
The norm to \(P\) gives
\(N_{D/P}t=N_{B/P}(p_0)^2N_{B/P}H\)
and \(N_{B/P}p_0=-\varpi^{-m}Q\). The norm to \(P'\) gives
\(N_{B/P'}H=f_\beta(\gamma')/f_\gamma(\gamma')^2=-M/Q'^2\).
Indeed \(H\) is the polynomial norm over \(P\) evaluated at
\(\gamma'\), divided by \(p_0^2\); applying \(\tau'\) conjugates
its coefficients over \(P/F\) while fixing this argument.
These are exactly the two identities needed for the preceding
comparison. The rest of the factors match by the descended
restriction of the label quotients.

In particular the conjugate-height boundary \(d=L_0\) is now
exhausted. Indeed at \(v=2i\) a compact quadratic field unlike
\(P\) must realize \(v_P f_{z'}(z)=2i+2\). By Lemma~\ref{calc:255q} this forces
the same break \(i\) and an unramified third quadratic field.
As \(m>4i\), the direct quadratic self-twist in Lemma~\ref{calcs:E4.7} then identifies this compact field as an actual inducing field.
\end{proof}

\section{Resultants, equal-depth interpolation and the inverse}\label{sec:end-E4}\runningguide{Part \thepart\quad\S\thesection\qquad Resultants, equal-depth interpolation and the inverse}

The resultant expresses the comparison at unequal depths in
terms of the two defining polynomials. We use its variation to
pass to equal Swan conductor and complete the inverse for split
restriction.

\subsection{Resultants at unequal depths}

\begin{proposition}[The resultant at deeper quadratic tests]\label{calcs:E4.46}\label{calc:255bc}
Keep the type of \eqref{calc:254a} and \eqref{calc:262a}, and its minimizing quadratic \(\tau_0\). Let \(\sigma\) be a quadratic supercuspidal tensor input of full depth greater than \(m/2\), with actual coefficient \(G\in K\), field label \(\Lambda_S\), and \(f(X)=N_{K/F}(G+X)\). Including scalar translates and depth-zero cores, one has
\begin{equation}\label{eq:calculation-127}
\fitmath{.86\linewidth}{{\displaystyle
 \frac{w_F(\Pi\times\sigma)}{w_F(\tau_0\times\sigma)^2}
  = \psi_F\!\left(2\Tr_{D/F}\beta-4\Tr_{E/F}\gamma\right)
       \frac{\chi_E(f(\gamma))^2}{\lambda_D(f(\beta))}
       \Lambda_S\!\left(\frac{f_\beta(-G)}{f_\gamma(-G)^2}\right)^{-1}.}}
\end{equation}
\end{proposition}
\begin{proof}
Put \(h=m/2,\ a=(m+1)/2\). The minimizing quadratic
\(\tau_0\) has compact coefficient \(\gamma=\varpi^{-a}z\)
and label \(\chi_E\). Write \(t>h\) for the full depth
of \(\sigma\). We use an actual coefficient \(G\) in its compact field \(K\), allowing a scalar shift of a minimal coefficient, and using a regular integral generator for a depth-zero core before the shift, as in \eqref{calc:275a}. Write \(\Lambda_S\) for the test label on ground times principal units, including the scalar twist by the norm. Write \(f_\beta,f_\gamma\) for the characteristic polynomials
of the two source coefficients. The last argument is a principal unit by the strict depth inequality.
In the corrected split case of Proposition~\ref{calc:255aj} only,
with \(P=E\subset D\), \(w=\beta-\gamma\) and \(X_0=G+\gamma\), this phase is \(\psi_P(2\Tr_{D/P}w)\) and the last argument is \(N_{P/F}N_{D/P}(1+w/X_0)\), using scalar extension to \(K\). Thus the expression in \eqref{eq:calculation-127} agrees
with the right side of \eqref{eq:calculation-130} in
Proposition~\ref{calc:255bd}. The compact calculation below
does not require an embedding of \(E\) in \(D\).

\proofstep{1}{Rescaled algebra}\hypertarget{proofstep:6168710}{}  Put \(c=\lceil t\rceil,\ \Delta=c-a\). We use the ideals \(P^j\), groups \(K_j\), \(\nu,l,b_0\) and \(H=\nu e_{12}\) of Proposition~\ref{calc:255av}, so \(l=b_0=c\) in the half-integral nonintegral chart and \(l=\lceil c/2\rceil,\ b_0=\lfloor c/2\rfloor+1\) in the integral chart. Write \(\psi_c(x)=\psi_F(\varpi^{-c}x)\), \(\kappa(R)=\psi_c(\tr(HR))\). We use \(z_c=\varpi^\Delta z,\ b_c=\varpi^\Delta b,\ y_c=\varpi^{2\Delta+1}y/\nu\). In the basis \(1,b_c,y_c,b_c y_c\),
\begin{equation*}
\fitmath{.987\linewidth}{y_c=f_{z_c}(b_c)/\nu,\qquad y_c^2=A(b_c)+B(b_c)y_c,\qquad
 \mathcal B=\varpi^c\beta=
           \begin{pmatrix}Z&AH\\H&Z+BH\end{pmatrix},}
\end{equation*}
where \(Z\) is the companion of \(z_c\), and \(A,B\) in the matrix are the new affine polynomials at \(Z\). Explicitly the old polynomials at \(\varpi^{-\Delta}X\) are multiplied by \((\varpi^{2\Delta+1}/\nu)^2,\varpi^{2\Delta+1}/\nu\), respectively. Their coefficients belong to \(\pp_F\), since \(\Delta\ge1\) in the nonintegral chart and \(\nu=1\) in the integral one. We use the same symbols for the split source \(\Sigma=\tau_0\boxplus\tau_0\), setting \(A=B=0\). The two matrices are congruent modulo \(\pp_F\), and in the nonintegral chart their blocks have positive chain order.

We use the test as the dual of the type with coefficient \(-G\). Put \(z'=-\varpi^c G\), with companion \(Z'\) and polynomial \(p\). Define
\begin{equation*}
\fitmath{.987\linewidth}{(f_{z_c}-p)(X)/\nu=Q_0+Q_1X,\qquad Q=Q_0+Q_1 Z,\quad
 Q'=Q_0+Q_1Z',\quad C=Q'-Q.}
\end{equation*}
Then \(Z'=Z+QH,\ Q'=Q(1+Q_1 H)\).
In the integral chart \(f_{z_c}\) reduces to \(X^2\), whereas
\(p(0)\) is a unit. In the nonintegral chart \(v_F(p(0))=1\)
and \(v_F(f_{z_c}(0))=2\Delta+1\ge3\). The differences of
the linear coefficients are divisible by \(\nu\) in either
chart. Thus \(Q_0\) is a unit and \(Q_1\) integral.
Since \(Z\) is nilpotent modulo the maximal ideal in the first
chart and has positive chain grade in the second, \(Q\) and hence
\(Q'\) are units of \(P^0\). For either source set
\begin{equation*}
\fitmath{.987\linewidth}{M=-Q'^2+A(Z')+Q'B(Z'),\quad
 X=y_c-Q(b_c)=p(b_c)/\nu .}
\end{equation*}
For the split source these formulas are in the algebra with \(y_c^2=0\). Denote its first expression by \(M_0=-Q'^2\). Both \(M\)'s are units of \(P^0\) commuting with \(Z'\). Their ratio is a principal field unit since the polynomial changes have coefficients in \(\pp_F\). The multiplication matrix \(M_X\) of Proposition~\ref{calc:255as} in the rescaled coordinates is a unit of the four-block order \(M_2(P^0)\): in the split case it is lower block triangular with diagonal \(-Q,-Q\), and in the actual case it is congruent to this matrix modulo \(\pp_F M_2(P^0)\). In both cases it commutes with \(\mathcal B\).

\proofstep{2}{Right projection with a possible middle grade}\hypertarget{proofstep:6171151}{}  Take for \(\Pi\) the rescaled vector of Proposition~\ref{calcs:E4.39}, and for \(\Sigma\) the lower parabolic section of \eqref{calc:275a}, with each quadratic in the scaled basis \(1,z_c\). Write \(W\) for either raw vector with value one at the identity. Its right eigenvalue at \(M_X\) is respectively
\begin{equation}\label{eq:calculation-128}
\fitmath{.86\linewidth}{\lambda_D(X),\qquad \chi_E(p(z_c)/\nu)^2.}
\end{equation}
The first is the even action in Proposition~\ref{calcs:E2.4},
since \(X\) is a field unit. For the second the split matrix
has diagonal blocks \(-Q,-Q\) and vanishing upper-right block.
Its lower factor belongs to \(n_-(P^0)\) and the repeated
diagonal action preserves the ball of the section by conjugation.
This gives the square of the field action at \(-Q\).

Write \(\mathcal I_j=M_2(P^j)\). For \(Y\in\mathcal I_l\) eliminate
\(1+Y=(1+U)(1+L)\)
with \(U\) strictly upper triangular and \(L\) lower triangular in \(\mathcal I_l\). These factors exist by triangular elimination since the two triangular parts preserve the ideals, and agree with the corresponding parts of \(Y\) modulo \(\mathcal I_{2l}\). Then
\begin{equation}\label{eq:calculation-129}
\fitmath{.86\linewidth}{W(1+Y)=\psi_c\tr(\mathcal B Y)\,
              \psi_c\tr(-\mathcal B UL).}
\end{equation}
Indeed the upper law is the generic character since the only entries below the diagonal of \(\mathcal B\) are its three subdiagonal entries \(1,\nu,1\). For the lower law the quartic physical weights, in ground orders, are \(0,w_0+\epsilon,2w_0+\delta/4,3w_0+\epsilon+\delta/4\) with \(w_0=t-h>0,\ \epsilon=c-t\). Diagonal increments have order \(\ge\lceil c/2\rceil\). Lower entries have at least that physical order as well: in the half-integral chart an entry of order \(\lfloor c/2\rfloor\) needing a gain of one is in position \(21\) of a block, where the gain is at least \(w_0+1/2\ge 3/2\). All lower entries therefore have physical grade \(>m\). The quadratic diagonal blocks similarly have grade \(>m/2\) in their period-two chains. For the split section the lower off-diagonal block is absorbed by its right invariance and the two diagonal blocks give the ordinary law, exactly the trace with the split matrix on \(L\). This proves \eqref{eq:calculation-129}.

The second factor of \eqref{eq:calculation-129} is one unless \(c=2l\) in the integral chart. In that case it depends only on \(Y/\varpi^l\bmod\pp_F\) and \(\mathcal B\bmod\pp_F\), so is the same function for both sources. Probability project the vectors onto the full right law
\begin{equation*}
\fitmath{.987\linewidth}{1+V\longmapsto\psi_c\tr(\mathcal B V),
                         \qquad V\in\mathcal I_{b_0}.}
\end{equation*}
The cross terms against \(\mathcal I_l\) vanish because \(l+b_0=c+1\) in the integral chart and \(\mathcal B\) has positive block order in the nonintegral chart, where \(l+b_0=2c\). Equation \eqref{eq:calculation-129} shows that all its values persist under projection. Also \(M_X\) normalizes the projecting group and commutes with the coefficient, so \eqref{eq:calculation-128} survives.

We use the test vector of \eqref{calc:275a}, with right trace at \(-Z'\) on \(K_{b_0}\). Retain its right scalar \(\Lambda_S\) on the principal field unit \(M/M_0\). Indeed one starts in the type, where principal field units act scalarly, including for a scalar shift and a depth-zero core as in Proposition~\ref{calcs:E4.36}. This matrix is in \(1+\pp_F P^0\) and commutes with \(Z'\), so the trace projection preserves the action. For \(c=2l\) the extra upper projection on \(n(\varpi^l\OO_F)\) also preserves it. Conjugating such an upper element by the ratio changes it by an element of \(K_{b_0}\) with zero trace phase: the linear difference pairs to zero by commutation and its product error has order \(2l+1\). No right scalar is needed for the individual \(M\)'s.

\proofstep{3}{Direct and dual support cuts}\hypertarget{proofstep:6174961}{}  Translate the projected source on the right by \(n_+(Q+J)\), with \(J=0\) except that for \(c=2l\) one may take \(J=\varpi^l(t_0+t_1Z)\), \(t_i\in\OO_F\). The averaging on \(P^{b_0}\) of Proposition~\ref{calcs:E4.36} is redundant by the full right law. The cuts there give the direct representatives \(g\in K_l\), and the dual representatives
\begin{equation*}
\fitmath{.987\linewidth}{C'=C+C_1,\quad C_1\in P^l e_{22},\qquad
       g=kM^{-1},\quad k\in K_l .}
\end{equation*}
Here are details of the support calculation. Put \(U=Q+J\).
It commutes with \(Z\), so the translated coefficient is
\[
 n_+(U)\mathcal B n_+(-U)=
 \begin{pmatrix}
 Z+UH& AH+UBH-UHU\\ H&Z+BH-HU
 \end{pmatrix}.
\]
In the direct integral comparison of the right upper-block law
at \(R\in P^{b_0}\) with the left phase \(\kappa(gR)\)
forces \(e_2^t(g-I)\in e_2^tP^l\).
In the dual integral write \(C'=v e_2^t\), initially with no
bound on \(v\), and \(P(g)=\left(\begin{smallmatrix}0&I\\g&0\end{smallmatrix}\right)\).
Take first \(D'=e_1r\in P^{b_0}\). Since \(C'D'=0\),
\[
 P(g)n_+(C')n_-(D')=
 \begin{pmatrix}I-D'C'&D'g^{-1}\\0&I\end{pmatrix}
 P(g)n_+(C').
\]
The left matrix is upper unipotent. Its phase is \(\psi_c(-rv)\)
since \(HD'=0\). On the right the terms \(AH,UBH\) vanish
against \(D'\). Replacing \(U\) by \(Q\) costs zero phase, so
the remaining phase is \(\psi_c(-\nu Q_1rQe_1)\).
Duality gives \(v-Ce_2\in P^l e_2\). In the nonintegral chart
this uses the row orders
\((\lceil c/2\rceil,\lceil(c+1)/2\rceil)\), whose
\(\psi_c\)-annihilator has the reversed orders.
In particular \(C'\) is now integral in the block order.

For general \(D'\in P^{b_0}\) set \(p_1=1+C'D'\) and
\(R=D'p_1^{-1}\). This is a bijection of \(P^{b_0}\) with
inverse \(R\mapsto R(1-C'R)^{-1}\). Block elimination gives
\[
 P(g)n_+(C')n_-(D')=
 n_+(Rg^{-1})P(g)n_+(p_1C')
       \diag(p_1,(1+D'C')^{-1}).
\]
Keep the left phase \(\kappa(Rg^{-1})\) exactly. In the remaining
right laws one may replace \(D'\) by \(R\), and \(C'\) by \(C\)
in terms paired with \(D'\). The errors have block grades at
least \(2b_0\) or \(l+b_0\), paired in the nonintegral chart
with coefficients of positive grade. The same bounds dispose
of \(J\) in the translated coefficient. Thus the coefficient
paired with \(R\), after subtracting the right lower law, is
\[
 \begin{aligned}
 &g^{-1}H+(Z+QH)C-C(Z+BH-HQ)+CHC-(AH+QBH-QHQ)\\
 &\qquad=g^{-1}H+[Z,C]+Q'HQ'-(A+Q'B)H
          =(g^{-1}-M)H .
 \end{aligned}
\]
Here \(Q'HQ'+[Z,C]=(Q')^2H\) and \(A(Z')H=A(Z)H\),
likewise for \(B\). No error has been multiplied by \(g^{-1}\).
Consequently \(g^{-1}e_1-Me_1\in P^l e_1\).

The direct row cut and the dual inverse-column cut give
\(g\in N_2\diag(d_1,1)K_l\) and
\(gM\in N_2\diag(1,d_2)K_l\), respectively.
For an upper element \(n(x)\in K_{b_0}\) commute its right
character through the \(K_l\) factor and, on the dual side,
through \(M\). This uses the same cross-term estimates and
\(MZ'=Z'M\). The left character then evaluates at \(d_1x\)
or \(d_2^{-1}x\), whereas the right coefficient gives \(x\)
since \(Z'_{21}=1\). Thus \(d_1,d_2^{-1}\) are one modulo
the diagonal ideal of \(P^l\), proving the displayed cuts.

On the direct cell the values are \(\kappa(g(Q+J))W(\diag(g,1))\), identical by \eqref{eq:calculation-129} since the top-left block is the same. The direct integral is nonzero for some common choice of \(J\).
When \(l=b_0\) the two right laws cancel after translation.
Otherwise \(c=2l\). Divide by \(\kappa(Q+J)\) and average
the two digits \(t_0,t_1\). The variable phase is
\(\psi_c(\varpi^l e_2^t(g-I)(t_0e_1+t_1e_2))\) since
\(Ze_1=e_2\). Thus the last row is the identity row modulo
\(P^{l+1}\). Repeating the test upper comparison at
\(x\in\varpi^l\OO_F\), now through \(K_{l+1}\), leaves only
the identity diagonal cell modulo \(P^{l+1}\). The normalized
integrand there is one, so the average is nonzero.

For the dual integral use the unperturbed \(M_X,M,Q'\). With \(P(g)\) as in Proposition~\ref{calcs:E4.36}, its exact algebra gives
\begin{equation*}
\fitmath{.987\linewidth}{N_0=P(M^{-1})n_+(Q')M_X
  =\begin{pmatrix}1-Q_1H&E_0\\0&1+(B_1-Q_1)H\end{pmatrix},
 \qquad E_0=B-Q+[A_1+(B_1-Q_1)B]H.}
\end{equation*}
Here \(A_1,B_1\) are the new linear coefficients. Insert \(M_X\) at inverse cost \eqref{eq:calculation-128} and remove \(N_0\) on the left at generic value \(\psi_c(\nu(2B_1-3Q_1))\). The remaining product is
\begin{equation*}
\fitmath{.987\linewidth}{N_0^{-1}\diag(1,k)N_0\;
      M_X^{-1}n_+(C_1+J)M_X .}
\end{equation*}
Both factors are in \(1+\mathcal I_l\). The two linear phases of their increments in \eqref{eq:calculation-129} are respectively \(\psi_c\tr(Z'(k-1))\) and \(\kappa(C_1+J)=\kappa(J)\). For the first use that the bottom-right block of \(N_0\mathcal B N_0^{-1}\) is \(M^{-1}(Z+Q'H)M=Z'\). For the second use commutation with \(M_X\). The cross term between the factors is invisible except possibly at \(c=2l\). There it depends only on their first digits and \(\mathcal B\bmod\pp_F\), just as the second phase of \eqref{eq:calculation-129} does. All these digits are identical for the two sources because \(N_0,M_X,\mathcal B\) agree modulo \(\pp_F\). Thus the entire residual value agrees pointwise. The test values at \(kM^{-1}\) and \(kM_0^{-1}\) differ by \(\Lambda_S(M/M_0)^{-1}\). The changes of variables have identical measures and absolute values since the \(M\)'s are units. This proves proportionality of the two dual integrals including the middle grade.

\proofstep{4}{Trace phase and scale normalization}\hypertarget{proofstep:6178094}{}  The remaining generic phase quotient is \(\psi_c(2\nu B_1)\), the trace phase of \eqref{eq:calculation-127} since \(\tr\mathcal B=2\tr Z+\nu B_1\). For the test argument use the rescaled polynomial identity
\[
 f_{\mathcal B}=f_{z_c}^2-\nu B f_{z_c}-\nu^2 A .
\]
At \(Z'\) the right side is \(-\nu^2 M\), since
\(f_{z_c}(Z')=\nu Q'\). The split value is \(-\nu^2 M_0\).
Cancelling the common scale gives
\(M/M_0=f_\beta(-G)/f_\gamma(-G)^2\).

Put \(S=\diag(I_2,\nu I_2)\). Conjugation by \(S\) restores
equal simple-root weights and fixes the direct argument, while
\[
 S P(g)n_+(C') S^{-1}=\nu^{-1} P(\nu^2 g)n_+(\nu^{-1}C').
\]
Thus the source contributes its central character at \(\nu^{-1}\).
The test transports, measure changes and functional-equation signs
are common. Restoring \(\psi_F\) from \(\psi_c\) adds the source
central character at \(\varpi^{2c}\) since the test has rank two.
The remaining central character multiplier is
\((\omega_\Pi/\omega_{\tau_0}^2)(\varpi^{2c}/\nu).\)
It removes exactly the common scale \(\varpi^{2c}/\nu\) in \(X=(\varpi^{2c}/\nu)f(\beta)\) and \(p(z_c)/\nu=(\varpi^{2c}/\nu)f(\gamma)\) of \eqref{eq:calculation-128}. The functional equations and multiplicativity now give \eqref{eq:calculation-127}. Work first with unitary data and then use unramified variation. All unequal-depth factors have only the dominant test slope in the conductor formula, and the Euler factors are one.
\end{proof}

\begin{proposition}[The arithmetic resultant at unequal depths]\label{calcs:E4.47}\label{calc:255bd}
In the corrected split family Proposition~\ref{calc:255aj}, with \(m\le u<2(m-2i)\), the arithmetic quadratic pair factor at every depth different from \(m/2\) has the same signed resultant as the compact factor. Thus the formulas for shallower and deeper tests in Proposition~\ref{calc:255as} and Proposition~\ref{calc:255bc} agree with the arithmetic factor, including scalar-dominant tests and depth-zero cores.
\end{proposition}
\begin{proof}
Assume Proposition~\ref{calc:255aj}, \(m\le u<2(m-2i)\), and use \(h=m/2,\ r=u/2,\ a=(m+1)/2,\ \delta=2m-u\). In particular \(r<m-2i,\ \delta>4i\). Write \(T=\Ind_{P/F}\chi,\ Y_{\rm ar}=\Ind_{P/F}(\chi R)\), with \(R\) the corrected quadratic of Proposition~\ref{calc:255af}, Corollary~\ref{calc:255ag}. We use \(\psi_F\) of conductor \(\pp_F\), and its trace pullback \(\psi_P\) of conductor exponent \(1-i\). Put \(w=\beta-\gamma\), so \(w\) is the raw coefficient of \(R\) at \(\psi_P\), \(v_Pw=-r-i\) in extended \(P\)-orders. Write \(\xi\) for its actual corrected field label on \(D/P\). The original quadratic mark at \(\gamma\) has compact label \(\chi_E=\chi\Delta\).

Let \(S\) be the quadratic tensor input of any full depth \(t\ne h\), including \(t=0\). We use a compact coefficient \(G\) over \(K/F\), allowing the ordinary scalar shift of a minimal core and using a regular integral lift for a depth-zero core. Write \(\Lambda_S\) for its field character on ground times principal units, \(\eta=\det S\), and \(f(X)=N_{K/F}(G+X)\). We use all norms in tensor products of étale algebras when fields coincide. Set
\begin{equation*}
\fitmath{.987\linewidth}{X_0=G+\gamma,\qquad F_0(Z)=f(\gamma+Z)=N+T_1 Z+Z^2,\qquad
 W=N_{D/P}(1+w/X_0).}
\end{equation*}
Here \(N,T_1\) are respectively norm and trace of \(X_0\) over \(P\) in \(K\otimes_F P\); the notation for \(W\) extends scalars to that algebra. Then the arithmetic answer is
\begin{equation}\label{eq:calculation-130}
\fitmath{.86\linewidth}{{\displaystyle
 \frac{w_F(Y_{\rm ar} S)}{w_F(T S)^2}
 =\psi_P(2\Tr_{D/P}w)\,
    \frac{\chi_E(f(\gamma))^2}{\lambda_D(f(\beta))}
    \Lambda_S\!\left(N_{P/F}W\right)^{-1}.}}
\end{equation}
The norm in the last term returns to \(K\). This is the arithmetic resultant. We verify the lower compact match below; the deeper compact comparison requires the same displayed quotient. No root extraction through the wild quadratic field occurs.

\proofstep{1}{Direct determination of the two coefficients}\hypertarget{proofstep:6181788}{}  We use the signed quadratic comparison and Lemma~\ref{calc:255ad}, Lemma~\ref{calc:255ac}. Put

\begin{equation*}
\fitmath{.987\linewidth}{M=\max(m,2t),\qquad d=M-i,\qquad L=d-r,\qquad
 k=\lfloor r/2\rfloor+1 .}
\end{equation*}
Thus \(L>i,\ k\le a-i,\ 2k>r\), and \(2L+k>(M+3L-i)/2>M/2=\max(t,h)\). The rank-two input \(\mathcal S=\chi S_P\) has pure depth \(d\). Above \(h\) use quadratic restriction at \(t>i\), below \(h\) the entire restriction has depth at most \(\max(t,2t-i)<m-i\) and \(\chi\) dominates. This includes splitting of the restriction, even with different initial character heights. Choose an actual ordinary quadratic coefficient \(X_1\) for \(\mathcal S\) at \(\psi_P\), using the two coefficients in the split case. There is no need to lift a compact field of \(S\). Write
\(F_1(Z)=\det(X_1+Z)=N'+T_1'Z+Z^2=F_0(Z)+E(Z).\)
Both roots of each polynomial have order \(-M\). We claim
\begin{equation}\label{eq:calculation-131}
\fitmath{.86\linewidth}{v_P(N'/N-1)\ge k,\qquad
 v_P(T_1'-T_1)\ge -M+k .}
\end{equation}
Indeed let \(\alpha\) run through all \(P\)-characters trivial on \(U_P^k\). The compact test for \(\Ind(\chi\alpha)\) can be taken at \(\gamma\) with label \(\chi_E\alpha\). To see this, keep the centre fixed in the residual Tate argument of Lemma~\ref{calcs:E4.19}. The residual subgroup for each ground twist has grade at least \(a-i\ge k\); the added character therefore gives exactly \(\alpha(\gamma+C)^{-1}\). The ordinary group and additive phase on the compact side stay fixed. The central character and the signed rank-two converse give the assertion.

Calculate the variation of \(w_P(\mathcal S\alpha)\) in two ways. Since \(\Sw\alpha\le k-1<r/2<d/2\), the ordinary quadratic scalar formula gives \(\alpha(N')^{-1}\), including by multiplication if split. The raw coefficient includes the full additive rescaling. By virtual induction the same variation is
\begin{equation*}
\fitmath{.987\linewidth}{\frac{w_F(\Ind(\chi\alpha)\otimes S)}
      {w_F(T\otimes S)}=\alpha(f(\gamma))^{-1} .}
\end{equation*}
The last equality is the signed unequal-depth quadratic pair formula: at the unchanged coefficient only the first label varies. The same norm occurs with a scalar shift in the test, including a shifted depth-zero type, by adding the scalar to the corresponding argument of the norm. In particular all unramified induction signs cancel. Separation on \(P^\times/U_P^k\) proves the first bound. This uses no quartic variation.

For the trace put \(b_*=d+1-k\). One has \(b_*\ge a,\ b_*>t,\ b_*>d/2\), using \(b_*\ge M+1-a\). On \(U_P^{b_*}\) compare the centre \(\chi^2(\eta\circ N_{P/F})\) with the trace \(T_1'\). The coefficient of \(\chi\) there is \(\gamma\). For the norm pullback, the quadratic term has grade \(>t\), and the trace has ground grade at least \(\lfloor(b_*+i+1)/2\rfloor>t/2\). Thus the raw coefficient of the centre is \(2\gamma+\Tr_{K/F}G=T_1\). Trace duality gives \(1-i-b_*=-M+k\), as required.

\proofstep{2}{Eliminating the lifted principal character}\hypertarget{proofstep:6184900}{}  Write \(p=\Tr_{D/P}w,\ n=N_{D/P}w\). In the two quadratic algebras Cayley--Hamilton gives
\begin{equation}\label{eq:calculation-132}
\fitmath{.86\linewidth}{\begin{aligned}
 N_{D/P}(1+w/X_0)&=c(1+y/X_0),&
 c=1-n/N,\quad cy=p+(n/N)T_1,\\
 N_{D/P}(1+w/X_1)&=c'(1+y'/X_1),
 \end{aligned}}
\end{equation}
where the primed quantities use \(N',T_1'\). Here \(c-1,c'-1\) have order \(2L\), \(v_P y,v_P y'\ge-r-i\), and
\begin{equation}\label{eq:calculation-133}
\fitmath{.86\linewidth}{v_P(c'-c)\ge2L+k,\qquad
 v_P(y'-y)\ge-M+2L+k .}
\end{equation}
Take a character \(\nu\) at the raw midpoint \(y'\), of height \(\le\lfloor r\rfloor\); assign the ordinary law by extension, taking the trivial character if the midpoint is already invisible on principal units. Put \(T_\nu=\Ind_{P/F}(\chi\nu)\). For positive height Lemma~\ref{calcs:E4.19} gives actual compact coefficient \(\gamma+y'\) and label \(\chi\nu\Delta'\), for the affine correction there.

We apply the signed quadratic pair formula of Propositions~\ref{calc:303b}--\ref{calc:303e} and the unequal-depth companion computation to \(R,\mathcal S\), normalizing by \(w_P(\mathcal S)^2\). If \(\mathcal S\) splits, use the two standard high scalar formulas instead. In raw normalization this gives
\begin{equation*}
\fitmath{.987\linewidth}{\frac{w_F(Y_{\rm ar} S)}{w_F(T S)^2}
 =\psi_P(2p)\xi(F_1(w))^{-1}
             \Lambda_{\mathcal S}(c'(1+y'/X_1))^{-1}.}
\end{equation*}
Indeed the quotient is the rank-zero induction of
\((R-2)\mathcal S\). For clarity, at conductor ideal \(\pp_P\)
use the two normalized quadratic formulas in the proof of
Proposition~\ref{calcs:A2.6}, with their individual signs by
Proposition~\ref{calcs:A2.8}. For an odd higher input divide its
absolute formula by its squared standard, which leaves its
field label only at \(N_{D/P}(1+w/X_1)\). The same principal
argument occurs for an unramified or scalar-dominant higher input.
To check the raw normalization put
\(\psi_P^\circ=\psi_P(s_0\,\cdot)\), \(v_Ps_0=-i\).
The normalized coefficients are \(w/s_0,X_1/s_0\).
The principal argument is unchanged, while the other argument is
\(F_1(w)/s_0^2\). Its inverse label gains \((\det R)(s_0)^2\),
exactly the determinant factor for changing \(\psi_P\) to
\(\psi_P^\circ\) in this quotient. The same cancellation in the
lower variation by \(\nu\) uses \(\nu(s_0)^2\). The compact character of \(\mathcal S\) on ground units is \(\eta_P\chi^2\). Its unknown value at \(1+y'/X_1\) is supplied by the lower scalar variation \eqref{eq:calculation-331}:
\begin{equation*}
\fitmath{.987\linewidth}{\Lambda_{\mathcal S}(1+y'/X_1)^{-1}
       =\frac{w_F(T_\nu S)}{w_F(T S)}
                    \psi_P(-2y')\nu(F_1(y')).}
\end{equation*}
For a scalar-leading \(\mathcal S\) use the chain of its
minimal core. The shifted coefficient is a chain shift of the
dominating order. On the residual subgroup of orders \(\ge d/2\)
the determinant twist by \(\nu\) is linear, since its height is
strictly less than \(d\). Its phase cancels the Fourier shift, and
the remaining multiplier \(1+y'/X_1\) acts by the principal
character of the core times the norm twist. The signed unequal-depth quadratic pair calculation downstairs gives
\begin{equation}\label{eq:calculation-134}
\fitmath{.86\linewidth}{\frac{w_F(T_\nu S)}{w_F(T S)}
 =\psi_P(2y')\,
   \frac{\chi_E(N)}{(\chi\nu\Delta')(F_0(y'))}\,
           \Lambda_S(N_{P/F}(1+y'/X_0))^{-1}.}
\end{equation}
This compares two true quadratic pairs. For \(t>h\) divide the two pair formulas normalized by \(w_F(S)^2\); the same higher denominator cancels. For \(t<h\) use the higher mark instead and the full unequal-depth formulas. If \(S\) has a lower minimal core, move its scalar translate to the mark in that calculation, adding the ordinary scalar coefficient to the mark. The determinant twist contributes the scalar at the common norm, precisely restoring the label \(\Lambda_S\) at the displayed argument. In particular this applies to a depth-zero core; the unramified induction sign is the same in both terms. When \(v_P y'\ge-i\), take \(\nu=1\) without moving the compact presentation. In this case the two variation formulas still hold with \(\Delta'(F_0(y'))\) interpreted as \(\Delta(N)\). Indeed \(1+y'/X_j\) has increment of order at least \(d\). The first variation at \(X_1\) is its ordinary trace \(\psi_P(2y')\); downstairs the \(\chi\) and \(\Lambda_S\) evaluations at \(F_0(y')/N\) and \(N_{P/F}(1+y'/X_0)\) give the same phase by adding their two linear terms. The errors are invisible since \(2d-M>-i\) and \(d>t\).

Two correction factors simplify. First \(\Delta'(F_0(y'))=\Delta(N)\). In fact the affine evaluation of \(f(\gamma+y')\) back at \(\gamma\) differs from \(f(\gamma)\) by
\((\Tr_{P/F}y')\gamma-(N_{P/F}(\gamma+y')-N_{P/F}\gamma)\).
Its relative order is at least \(2M-m-\lfloor r\rfloor>2i\), by the quadratic trace bound \(v_P\Tr_{P/F}x\ge v_Px+i\) and \(m-\lfloor r\rfloor>2i\). Second,
\(\lambda_D(f(\beta))=\xi(F_0(w))\,\chi(N_{D/P}F_0(w))\,\Delta(N)^2 .\)
Indeed \(\ell^{-1}f(\beta)=f(\gamma)+\varpi^{1-2a}Y_0\) in Proposition~\ref{calcs:E4.22}, by the defining equation of \(b=\varpi^a\beta\). Its relative increment in the auxiliary quadratic field has order \(4(M-m)+\delta\ge\delta\), whose norm increment has \(P\)-order at least \(\lceil\delta/2\rceil>2i\). Both simplifications now follow from Lemma~\ref{calcs:E4.20}. Finally
\begin{equation*}
\fitmath{.987\linewidth}{N_{D/P} F_0(w)=N^2 N_{(K\otimes P)/P} W
                             =N c^2 F_0(y).}
\end{equation*}
Substituting shows that \eqref{eq:calculation-130} is equivalent to the triviality of the following product:
\begin{equation}\label{eq:calculation-135}
\fitmath{.86\linewidth}{\xi\!\left(\frac{F_1(w)}{F_0(w)}\right)
 \nu\!\left(\frac{F_0(y')}{F_1(y')}\right)
 \chi\!\left((c'/c)^2\frac{F_0(y')}{F_0(y)}\right)
 \Lambda_S\!\left(N_{P/F}
             \left(\frac{c'}c\frac{X_0+y'}{X_0+y}\right)\right).}
\end{equation}
\proofstep{3}{Cancellation of the four ordinary phases}\hypertarget{proofstep:6189986}{}  Let \(\partial c,\partial y\) denote the first variations with respect to \(N,T_1\) in the direction \(N'-N,T_1'-T_1\) in \eqref{eq:calculation-132}; write \(\dot F_0\) for the ordinary derivative in its argument. Replacing \(c'-c,y'-y\) by these variations in \eqref{eq:calculation-133} improves the respective error orders by another \(k\), by the unit denominator \(1-n/N\) and expansion in \((N'-N)/N\). The first two factors of \eqref{eq:calculation-135} are ordinary since \(k>r/2\). The last two are ordinary since \(2L+k>\max(t,h)\), and the norm to \(K\) has increment of ground order at least \((2L+k)/2>t/2\). The omitted quadratic norm term there has order at least \(2L+k>t\). Thus the total exponent in \(\psi_P\) is
\begin{equation}\label{eq:calculation-136}
\fitmath{.86\linewidth}{\Tr_{D/P}\frac{w E(w)}{F_0(w)}
       -\frac{yE(y)}{F_0(y)}
       +T_1\frac{\partial c}{c}
       +\left(2-y\frac{\dot F_0(y)}{F_0(y)}\right)\partial y .}
\end{equation}
For the first two terms errors after the midpoint multiplication have \(P\)-order at least \(-r-i+2k>-i\). This includes replacing \(y'\) by \(y\) in the second term by \eqref{eq:calculation-133}. For the last two, combine the \(\gamma\) and \(G\) phases as the trace of \(X_0(\partial c/c+\partial y/(X_0+y))\) in the quadratic algebra. Their discarded orders are at least \(-M+2L+2k>-i\). These bounds explain why no unidentified digit of an upper compact coefficient is used.

Finally \eqref{eq:calculation-136} vanishes identically.
Let \(Y\) be the companion with trace \(T_1\), norm \(N\),
and vary its last column by the indicated first variations.
Put \(L_z=I+zY^{-1}\). For a fixed scalar \(z\) the inverse rule
and cyclicity give
\[
 -\tr(Y L_z^{-1}\partial L_z)
 =z\tr((Y+zI)^{-1}\partial Y)
 =zE(z)/F_0(z).
\]
The expression on the left is additive on products of such
matrices, since each commutes with \(Y\).
Apply it to the identity
\(N_{D/P}(I+wY^{-1})=cL_y\) of \eqref{eq:calculation-132},
which holds also over the dual numbers by Cayley--Hamilton.
The two conjugate factors on the left give the first trace
in \eqref{eq:calculation-136}. On the right we obtain
\[
 -T_1\partial c/c+yE(y)/F_0(y)
       -\tr(Y(Y+yI)^{-1})\partial y .
\]
The last trace is \(2-y\dot F_0(y)/F_0(y)\), as required.
This proves \eqref{eq:calculation-135}, hence \eqref{eq:calculation-130}.

\proofstep{4}{Precision of the phase reduction}\hypertarget{proofstep:6192332}{}  The bound on \(p+(n/N)T_1\) uses \(v_Pp\ge-r-i\) and \(v_P((n/N)T_1)\ge-M+2L\). In comparing the two values of \(y\), variation of the denominator times \(p\) costs at least \(-M+3L+k\). Thus \eqref{eq:calculation-133} follows from \eqref{eq:calculation-131} with the new \(k\). The transferred coefficient \(y'\) has height at most \(\lfloor r\rfloor\), as required for Lemma~\ref{calcs:E4.19}. In \eqref{eq:calculation-134}, after conjugating the lifted quadratic character, the norm of the scalar \(c'\) contributes \(\eta(N_{P/F}c')\chi(c')^2\). The quotient of \eqref{eq:calculation-134} by the two determinant terms leaves precisely the four arguments of \eqref{eq:calculation-135}, with \(\nu\) evaluated on the inverse variation of the polynomial. The first two arguments have relative order at least \(k\) in \(P\)-units. The remaining ones have order at least \(2L+k\) before the norm. The last trace error is invisible since \(2L+2k>d=M-i\). The matrix variation uses no division by a difference of roots. Thus every estimate for \eqref{eq:calculation-132}--\eqref{eq:calculation-136} remains valid, including \(t\le i\).

\proofstep{5}{Compact matching for \(t<h\)}\hypertarget{proofstep:6193666}{}  For \(t<h\) the squared equal-rank formula gives
\begin{equation*}
\fitmath{.987\linewidth}{w_F(TS)^2=
        \psi_F(4\Tr_{P/F}\gamma+4\Tr_{K/F}G)
        \chi_E(f(\gamma))^{-2}
        \Lambda_S(N_{P/F}(G+\gamma))^{-2}.}
\end{equation*}
Here one can check the sign even before squaring. For a
ramified test core use the absolute formula in
Proposition~\ref{calcs:A2.6}. For an unramified core induced from
\(\zeta\) the corresponding formula has an extra minus sign with
\(\zeta\) as label. But \(N_{P/F}(G+\gamma)\) is \(N_{P/F}\gamma\)
times a principal unit and has \(K\)-order \(-m\), odd.
On ground times principal units the compact label is
\((-1)^{v_K(\cdot)}\zeta\), absorbing exactly this sign, also at
depth zero. A scalar twist transferred between the two labels is
evaluated on the same ground resultant by transitivity of the two
norms. This gives the same normalization as in
\eqref{eq:calculation-134}. Multiply by \eqref{eq:calculation-130} and use \(w=\beta-\gamma\) and interchange the two norms:
\begin{equation*}
\fitmath{.987\linewidth}{w_F(Y_{\rm ar}S)=\psi_F(2\Tr_{D/F}\beta+4\Tr_{K/F}G)
             \lambda_D(f(\beta))^{-1}
             \Lambda_S(N_{D/F}(G+\beta))^{-1}.}
\end{equation*}
This is exactly \eqref{eq:calculation-121} for the dual test with coefficient \(-G\) and inverse compact label.

\proofstep{6}{Compact matching for \(t>h\)}\hypertarget{proofstep:6194544}{}  For \(t>h\) we have \(N_{P/F}W=f_\beta(-G)/f_\gamma(-G)^2\) and the trace phase in \eqref{eq:calculation-130} is precisely that of \eqref{eq:calculation-127}. The denominators agree by Propositions~\ref{calcs:A2.8}--\ref{calcs:A2.11}. Thus both unequal-depth comparisons are signed. At \(u=m\), use Lemma~\ref{calcs:E4.19} and the quartic endpoint checks in Corollary~\ref{calcs:E4.23}. For a split restriction use the algebra \(P\times P\) with its two separate characters even for coincident coefficient entries. Adding \(c_\chi\) to each coefficient is the ordinary scalar shift above \(d/2\) by strict depth inequality, just as for a translated core.
\end{proof}

\subsection{High tests and precision of the mark}

\begin{corollary}[High tests below the doubled depth]\label{calcs:E4.42}\label{calc:255ay}
In Proposition~\ref{calc:255aj}, put \(e_F=v_F(2)\). Both the signed comparison and the standard-product identity \eqref{eq:calculation-124} hold for every
\(t>m-\min(i,e_F).\)
\end{corollary}
\begin{proof}
It remains to treat \(t<m\).

\proofstep{1}{Compact block and phase bounds}\hypertarget{proofstep:6195586}{}  We use the vectors of Proposition~\ref{calcs:E4.39} and its notation. The block \(n_-(P^0)\) still acts trivially: its minimum physical grade is at least \(4(t-m/2)+\delta>2m\), including the compensating upper entry at a half-integral scale. All diagonal increments in \(K_l\) have ground order at least \(\lceil c/2\rceil>m/4\). The lower entries inside a diagonal block in \(K_l\) have physical order, in ground units, at least \(t-m/2+\epsilon+\lfloor c/2\rfloor>m/2\); this uses \(m>4i,\ t>m-i\). For diagonal units the ordinary phase after rescaling is determined by \(\varpi^{-a}\Tr z\) in the first block and \(\varpi^{-a}(\Tr z+\varpi B_1)\) in the second. Their orders are at least \(-\lfloor(m-i)/2\rfloor\), by \(v_F(\Tr z)\ge\lceil(i+1)/2\rceil\) and \(v_E B\ge2i+1\). Hence the required diagonal units fix the vector and the reference, the latter also by taking the centre of the former.

For the repeated lower root of Proposition~\ref{calcs:E4.39}, its individual physical grades are \(4(c-m/2)>m\), so we have the ordinary law. The sum has coefficient
\(\varpi^{c-2a}(-2Nz+\varpi B_0)\) of order at least \(c-m+\min(e_F,i+1)>0\). Thus the repeated law is again trivial. The rest of the proof of Proposition~\ref{calcs:E4.39} uses only these assertions. This proves the compact identity.

Since \(i<m/4\), this range lies above \(m/2\). The comparison in Proposition~\ref{calc:255bd} transfers the compact identity to \(Y\), with the same determinant and the same quadratic tensor input.
\end{proof}

\begin{corollary}[High tests from the precision of the mark]\label{calcs:E4.44}\label{calc:255ba}
In Proposition~\ref{calc:255aj} put \(k=\lfloor\delta/4\rfloor\), so
\(m\le u<2(m-2i),\qquad \delta=2m-u,\qquad i\le k,\qquad 4k<m.\)
Let \(Y=\Ind_{P/F}(\chi R)\) be the corrected arithmetic class, \(D_1=\det R\), and write \(T,T_1\) for the inductions of \(\chi,\chi D_1\), with compact quadratics \(\tau_0,\tau_1\). For every quadratic supercuspidal tensor input \(\sigma\) of depth \(t\) with
\(c=\lceil t\rceil\ge m-k\)
one has the signed factorization
\begin{equation*}
\fitmath{.987\linewidth}{\gamma(s,\Pi\times\sigma,\psi)
     =\gamma(s,\tau_0\times\sigma,\psi)\,
       \gamma(s,\tau_1\times\sigma,\psi)
     =\gamma(s,Y\otimes S,\psi),}
\end{equation*}
where \(S\) is the parameter of \(\sigma\). This includes \(t\ge m-i\) and \(t>m-\delta/4\), without parity restrictions on \(i,c\).
\end{corollary}
\begin{proof}
Indeed \(2t-i\ge 2m-2k-1-i>u\) since \(\delta\ge4k+1\) and \(i\le k\). Over \(P\), \(\chi S_P\) has this break, which exceeds \(m-i\). An application of \cite[4.6]{DeligneHenniart} under its strict slope hypothesis against \(R-1-D_1\), induction in dimension zero and the signed rank-two result Propositions~\ref{calc:303b}--\ref{calc:303e} give the arithmetic product. All paired factors have the dominant test break and trivial Euler factors. Finally \(t\ge m-k-1/2>m/2\) since \(4k<m\) and \(k\ge i\ge1\). Hence Proposition~\ref{calc:255bd} identifies the quartic factor with the arithmetic product just obtained.
\end{proof}

\subsection{Interpolation at equal Swan conductor}

\begin{proposition}[All equal-Swan tests in the split range]\label{calcs:E4.48}\label{calc:255be}
In Proposition~\ref{calc:255aj} the full signed comparison holds at every test of
Swan \(m\).
\end{proposition}
\begin{proof}
We complete the proof for
\(S(T,T')=m+d,\ d>L_0=m-2i\); the conjugate-height boundary
and smaller values were settled above. We can omit tests induced
from the common field, already treated. We apply Lemma~\ref{calc:255aw}, with
\begin{equation*}
\fitmath{.987\linewidth}{v=m-d<2i,\qquad b=j=(u+1)/2,\quad k=m-b\ge2i,\qquad
 n_0=\max(a-v,\lfloor d/2\rfloor)\ge a-i .}
\end{equation*}
Here \(b\le L_0\), and \(n_0\le\lceil d/2\rceil\).
There is no need to increase the ramification index.

Take a true raw midpoint \(\gamma\) of \(\chi\) by Step~(1) of
Proposition~\ref{calcs:E4.43}. Use the marked inverse in this
presentation, including its \(\beta,\lambda_D,\xi_{\rm corr}\).
Proposition~\ref{calcs:E4.26} identifies both classes before
any nonminimizing comparison. Throughout the moving calculation
only the quadratic mark is varied in the rank-two pair formula.
The chosen quartic presentation is held fixed for specialization. Denote the compact
test field by \(E'=F[\gamma']\) and its label by \(\Lambda'\).
Choose \(\gamma'\) as in Lemma~\ref{calcs:E4.40}, so \(Q\) is the ordinary
choice for \(\theta\). The following notation is raw, at
\(\psi_P=\psi_F\Tr_{P/F}\) of conductor exponent
\(1-i\):
\begin{equation*}
\fitmath{.987\linewidth}{\begin{gathered}
 F_0(x)=f_{\gamma'}(\gamma+x),\quad f=F_0(0)=-\varpi^{-m}Q,
 \quad H=\gamma-\gamma^\sigma,\qquad V=\beta-\gamma,\\
 Z_*=\chi (T'|_{W_P})^\vee,\quad
 c=(d+L_0)/2=m-i-v/2>b .
 \end{gathered}}
\end{equation*}
The high input \(Z_*\) is irreducible by the exclusion of common
induction, with depth \(c\) by the conductor and projection formula.
Write \(X,\Lambda_X\) for its full ordinary coefficient and label
as in \eqref{calc:281b}, now at the raw additive character, and
\(P_X(x)=N_X(X+x)\). Thus \(v_P X=-m+v/2\) in ground units.
The two roots of \(F_0\) have the same order: if \(E'\ne P\)
use the conjugation over \(P\) in \(PE'\) and \(v_P f=-2m+v\);
if \(E'=P\), the difference of the two distances from
\(\gamma\) comes from conjugating \(\gamma\), of difference
order \(-m+i\), which forces equal orders since \(v<2i\).

\proofstep{1}{A moving angular integral}\hypertarget{proofstep:6200694}{}  Let \(\alpha\) be any character of
\(P^\times\) of height \(b\) with true raw midpoint \(p\).
Put \(\gamma_p=\gamma+p,\ y=\varpi^a p,\ z_p=z+y\).
Then \(v_P y=1+k-i\), and \(\gamma_p\) is a true raw midpoint
of \(\chi\alpha\). The compact label of
\(T_\alpha=\Ind_{P/F}(\chi\alpha)\) here is
\(\chi\alpha\Delta_p\), with
\begin{equation}\label{eq:calculation-137}
\fitmath{.86\linewidth}{\Delta_p(r+s z_p)=\Delta(r+s z)
                                      \qquad(r,s\in F).}
\end{equation}
For clarity, including \(b=L_0\), use the presentation
at this true midpoint and the Tate-shell argument of Lemma~\ref{calc:255ac}.
For a scalar twist of height \(h\), the shell grade at the two
raw centres is
\(\max(m,2h)-i+1-\max(a,h+1)\ge a-i\).
This is at least \(\lfloor b/2\rfloor+1\), so the residual
\(\alpha\)-term cancels the change by \(p\). The lower and
upper compact standards therefore give
\(\Delta_p(\gamma_p+C)=\Delta(\gamma+C)\) for scalar midpoints
\(C\) of negative order and at zero. Integral \(C\) are then
automatic by Lemma~\ref{calc:255ad}, and the common ground restriction proves
\eqref{eq:calculation-137}. No multiplicativity of a proposed label at a boundary
digit has been assumed.

Write \(Z,Z_p,Z'\) for the companion matrices and \(H_0=\varpi e_{12}\).
We use the polynomial \(Q_p=(f_{z_p}-f_{z'})/\varpi\), so
\(Z'=Z_p+Q_p(Z_p)H_0=Z+QH_0\). Its valuation at \(z_p\) is
still \(v\), by the two distances just established. For
\(e=1+r+s z\in U_P^{n_0}\) set \(e_p=1+r+s z_p\).
We use \(M_e,M_{e_p}\) for the respective multiplication matrices.
The difference \(Z_p-Z\) has grade at least \(k+1\): the
distance product in \(f_{z_p}(z)\) has order at least
\((1+k-i)+(1+i)=k+2\). Thus
\begin{equation*}
\fitmath{.987\linewidth}{v_P(s y)\ge n_0+k-i\ge a,\qquad
 M_{e_p}-M_e=s(Z_p-Z)\in\frP_2^{n_0+k}.}
\end{equation*}
Let \(\theta_p\) be the quotient character of Lemma~\ref{calcs:E4.40} at the
moved presentation. By \eqref{eq:calculation-137}, the true ordinary laws of
\(\alpha,\chi\alpha\), and the matrix law at \(Z'\),
\begin{equation*}
\fitmath{.987\linewidth}{\frac{\theta_p(e_p)}{\theta(e)}
   =\psi_a\!\left(\Tr_{P/F}
             (y(e-1)+z_p s y/e)
          -\tr(Z's(Z_p-Z)M_e^{-1})\right).}
\end{equation*}
Both denominators can be dropped: the respective errors have
grade at least \(2n_0+k-i+1\ge2a+1-i\) in the field and
\(2n_0+k+1\ge2a+1\) in the matrix chain. The first trace
then equals
\(\tr(Z_p(M_{e_p}-1)-Z(M_e-1))\).
Consequently, with \(\kappa(B)=\psi_a\tr(H_0B)\),
\begin{equation*}
\fitmath{.86\linewidth}{\theta_p(e_p)\kappa(Q_p(Z_p)(M_{e_p}-1))
              =\theta(e)\kappa(Q(M_e-1)).}
\end{equation*}
In particular \(Q_p\) is already the ordinary choice on
\(U_P^{\lfloor d/2\rfloor+1}\). Averaging that subgroup cuts
both integrals of \eqref{calc:270c} to \(U_P^{\lceil d/2\rceil}\)
(or one can use the larger domain \(U_P^{n_0}\)).
The additive isometry \(e\mapsto e_p\) preserves measure there.
Thus \(I_p/I=\kappa(Q_p(Z_p))/\kappa(Q)\).

We apply the unsquared row calculation of \eqref{calc:270d}, \eqref{calc:270e} to the
two tests. Its varying prefactor before the angular phase is
\(\psi_a(-\varpi Q_1)\chi_E(f)^{-1}\Lambda'(f_\gamma(\gamma'))\)
up to a fixed test sign. The change of the conjugate angular
phase contributes the same additive ratio as this prefactor
since \(\varpi((Q_p)_1-Q_1)=-\Tr_{P/F}y\).
Put
\begin{equation*}
\fitmath{.987\linewidth}{D(x)=1+x(H-x^\sigma)/f,\qquad
 L(x)=f_{\gamma+x}(\gamma')/f_\gamma(\gamma').}
\end{equation*}
By \eqref{eq:calculation-137}, the changed \(\Delta\)-argument divided by the original
one is \(D(p)\): evaluating the affine polynomial
\(f_{\gamma'}-f_{\gamma_p}\) at \(\gamma\) gives \(f+p(H-p^\sigma)\).
The exact ratio is therefore
\begin{equation}\label{eq:calculation-139}
\fitmath{.86\linewidth}{\frac{w_F(T_\alpha\otimes(T')^\vee)}{w_F(T\otimes(T')^\vee)}
       =\psi_P(2p)\,\chi(F_0(p)/f)^{-1}\,
          \alpha(F_0(p))^{-1}\Delta(D(p))^{-1}\Lambda'(L(p)).}
\end{equation}
We have used signed rank-two comparison in Propositions~\ref{calc:303b}--\ref{calc:303e}.
By induction and the low standard of \(Z_*\), this same ratio is
\(\psi_P(2p)\Lambda_X(1+p/X)^{-1}\alpha(P_X(p))^{-1}\).
For a translated minimal core use the full coefficient and
the principal action including its norm twist, as in Step~(2)
of Proposition~\ref{calcs:E4.47}.

\proofstep{2}{The interpolation character}\hypertarget{proofstep:6205175}{}  We use the unramified tower of
degrees \(2^r\). The local unramified lifting theorem, iterated
quadratically, covers primitive and imprimitive odd types.
For \(Z_*\) use also the split lift of an unramified induction
and scalar twists as in \eqref{calc:289d}, \eqref{calc:300b}. All needed principal
unit labels commute with these norms. The coefficient choice
for \(\theta\) persists: on an ordinary unit of the first field
its multiplier is a test field unit times \(1+Y\) of matrix
grade \(a\) or higher. The product over the two unramified
conjugates gives the norm of the first multiplier. Its test
label is the lifted label by the ordinary matrix trace, just
as in the angular descent for the unramified companion.
The ordinary linear phase also descends since the product
of two increments of grade \(n=\lfloor d/2\rfloor+1\)
has \(2n+v+1\ge m+2\) after multiplication by \(QH_0\).
Thus \eqref{eq:calculation-139} holds on every such base, for all midpoint units
and all lower parts of \(\alpha\). In this assertion the
possibly unramified signs of the first field labels in \eqref{eq:calculation-137}
cancel, and only principal units enter the quotients.

Take \(e_0\in P\) of order \(-b-i\) and \(x=e_0Y\) for a
unit \(Y\). Set
\(R(x)=F_0(x)/P_X(x),\qquad D_0(x)=1+x(H+x)/f .\)
Varying \(\alpha\) with fixed midpoint in \eqref{eq:calculation-139} gives
\(R(x)\in U_P^{k_b},\ k_b=\lfloor b/2\rfloor+1\).
In fact \(R(e_0Y)-1\in\pp_P^{k_b}\OO_P[[Y]]\)
coefficientwise, by clearing the denominator normalized by
\(P_X(0)\) and using the arbitrarily large unramified residue
fields as in \eqref{calc:300b}.

Let \(C=P\otimes_F E'\), \(a_0=\gamma-\gamma'\in C\).
Let \(J/P\) be the quadratic algebra with generator \(a_1\)
of trace \(H\), norm \(f\). Its roots have order \(-m+v/2\)
since \(v<2i\); the same filtered assertion suffices in the
double-root case by taking the determinant on the quadratic
algebra. For \(g(t)\in1+t\OO_P[[t]]\) define
\begin{equation*}
\fitmath{.987\linewidth}{\Phi(g)=
   \frac{\Lambda_X(g(e_0/X))\,
         \Lambda'(N_{C/E'}g(e_0/a_0))}
        {\chi(N_{C/P}g(e_0/a_0))\,
         \Delta(N_{J/P}g(e_0/a_1))}.}
\end{equation*}
All substitutions have positive order since \(c>b\).
The character is continuous and commutes with the indicated
unramified norms, by transitivity and the preceding label laws.
At \(g=1+Yt\) the three norms are \(L(x),F_0(x)/f,D_0(x)\)
respectively. Thus \eqref{eq:calculation-139} gives
\begin{equation}\label{eq:calculation-140}
\fitmath{.86\linewidth}{\Phi(1+Yt)=\psi_P(x(R(x)-1))\,\Delta(D(x)/D_0(x)).}
\end{equation}
\proofstep{3}{The derivative term}\hypertarget{proofstep:6207819}{}  Write
\(\psi_P^\circ=\psi_P(s_0\,\cdot)\) for the normalization
of \eqref{calc:298u}, with \(s_0=\gamma/H,\ v_Ps_0=-i\), and
\(\partial Y=s_0(Y-Y^\sigma)\). This is the operator
\(\delta\) of \eqref{calc:300a} with generator \(\gamma\).
As \(\Delta\) kills \(U_P^{2i+1}\), on \(U_P^{i+1}\) it reads
\(\Delta(1+x_0)=\psi_P^\circ(c_0 x_0)\) with \(v_P c_0\ge-2i\).
Now
\begin{equation*}
\fitmath{.987\linewidth}{\frac{D(x)}{D_0(x)}=1-\frac{x(x+x^\sigma)}{fD_0(x)} .}
\end{equation*}
Its increment has order at least \(2(k-i)-v+i>i\),
using \(v_P(2)\ge i\). In the phase of \eqref{eq:calculation-140} write
\(x+x^\sigma=(e_0+e_0^\sigma)Y- (e_0^\sigma/s_0)\partial Y\).
The coefficients multiplying \(\partial Y\) have orders at least
\(2k-3i-v>-i\). All series coefficients tend to zero, so
\eqref{calc:300a} applies. Its Vandermonde proof uses only arbitrarily
large unramified residue fields and the surjectivity of their
traces, hence the tower of degrees \(2^r\) suffices.

Take \(G\) the companion matrix of \(V=\beta-\gamma\) over \(P\),
with trace \(r\), norm \(n\), and use its valuation basis.
Thus \(S=G/e_0\) has filtered order \(b-u/2=1/2\).
For \(g(t)=\det(1+tS)\), \eqref{calc:300a} gives
\begin{equation}\label{eq:calculation-141}
\fitmath{.86\linewidth}{\Phi(g)=
          \xi_{\rm corr}(R(V))\
          \Delta\!\left(
           \frac{\det(1+G(H-G^\sigma)/f)}{\det D_0(G)}
                                      \right).}
\end{equation}
Indeed the first exponent is
\(\psi_P(\Tr_{D/P}(V(R(V)-1)))\),
the ordinary value because \(v_D(R(V)-1)\ge2k_b\ge j\).
In the second exponent \(G^\sigma\) denotes entrywise
conjugation. The substituted trace is exactly the trace of
\(-G(G+G^\sigma)(fD_0(G))^{-1}\) times \(c_0\), by cyclicity.
This matrix has filtered order \(>i\) by the same conjugation
gain on every entry. Hence the determinant of one plus it
differs from one plus its trace only in order \(>2i\).
Multiplication by \(D_0(G)\) gives the ratio in \eqref{eq:calculation-141}.
This argument never conjugates an eigenvalue in \(D\).

\proofstep{4}{Evaluation of the determinant}\hypertarget{proofstep:6209922}{}  Write
\(t_D=f_{\gamma'}(\beta)=F_0(V)\). We claim
\begin{equation}\label{eq:calculation-142}
\fitmath{.86\linewidth}{\Delta(\det(1+G(H-G^\sigma)/f))
       =\Delta\big(N_L(\ell^{-1}t_D)/f^2\big).}
\end{equation}
The determinant expands to
\begin{equation*}
\fitmath{.987\linewidth}{1+\frac{Hr-rr^\sigma+n+n^\sigma}{f}
               +\frac{n(H^2-Hr^\sigma+n^\sigma)}{f^2},}
\end{equation*}
since \(\tr(G G^\sigma)=rr^\sigma-n-n^\sigma\).
To compare it, put
\(\bar A(X)=\varpi^{-2m}A(\varpi^aX),\  \bar B(X)=\varpi^{-m}B(\varpi^aX)\) using \eqref{calc:254a}.
In \(f_\beta=f_\gamma^2-\bar B f_\gamma-\bar A\), evaluation
and division using the product of
\((X-\gamma)^2-r(X-\gamma)+n\) and its conjugate give
\begin{equation*}
\fitmath{.987\linewidth}{\bar A(\gamma)=-n(H^2-Hr^\sigma+n^\sigma),\qquad
 \bar B(\gamma)=Hr-rr^\sigma-n-n^\sigma .}
\end{equation*}
The auxiliary norm divided by \(f^2\) is
\(1+\bar B(\gamma)/f-\bar A(\gamma)/f^2\).
The difference is \(2(n+n^\sigma)/f\), of order at least
\(\delta-v>2i\), since \(v_Pn=-u-2i\) and the trace gains \(i\).
Both expressions are principal units. This proves \eqref{eq:calculation-142}.

\proofstep{5}{Signs in the unequal-depth quotient}\hypertarget{proofstep:6211119}{}  In the definition of \(\Phi(g)\) the three
norms now give respectively
\begin{equation*}
\fitmath{.987\linewidth}{\frac{f_\beta(\gamma')}{f_\gamma(\gamma')^2},\qquad
 \frac{N_D t_D}{f^2},\qquad \det D_0(G).}
\end{equation*}
The first two identities follow by taking the commuting
determinants over the two quadratic algebras. Combine \eqref{eq:calculation-141}, \eqref{eq:calculation-142}
and apply the signed unequal-depth formula of
Proposition~\ref{calcs:A2.8} over \(P\) to \((R_{\rm corr},Z_*)\).
Here \(c>u/2\), and the quotient is obtained by induction of
\((R_{\rm corr}-2)Z_*\), giving
\begin{equation*}
\fitmath{.987\linewidth}{\frac{w_F(Y_{\rm corr}\otimes(T')^\vee)}
      {w_F(T\otimes(T')^\vee)^2}
   =\frac{\psi_P(2\Tr_{D/P}V)}
          {\Lambda_X(g(e_0/X))\,\xi_{\rm corr}(P_X(V))}.}
\end{equation*}
Indeed \(g(e_0/X)=N_{D/P}(1+V/X)\).
The raw rescaling of Step~(2) of Proposition~\ref{calcs:E4.47}
absorbs \((\det R_{\rm corr})(s_0)^2\) into \(P_X(V)\).
Since \(P_X(V)R(V)=t_D\), substitution of
\(\xi_{\rm corr}\) from Proposition~\ref{calc:255af} leaves exactly
\begin{equation*}
\fitmath{.987\linewidth}{\psi_a(2\varpi B_1)\lambda_D(t_D)^{-1}
           \chi_E(f)^2
           \Lambda'\!\left(f_\beta(\gamma')/f_\gamma(\gamma')^2\right).}
\end{equation*}
This is Lemma~\ref{calcs:E4.40}, with the ground sign in \(f=-\varpi^{-m}Q\)
removed by squaring. Thus all remaining tests of equal depth
agree with their individual signs. The exponents and full
local factors follow as before.
\end{proof}

\begin{proposition}[All nonminimizing tests at equal Swan]\label{calcs:E4.49}
For the induced split family \(m\le u<2(m-2i)\), the individual signed comparison holds at every nonminimizing equal-Swan test, namely \((u+1)/2\le d\le m\). The comparison includes both inducing fields at \(d=m-2i\), and both the field and split algebras above that boundary.
\end{proposition}
\begin{proof}
For the induced split family \(m\le u<2L_0\), use \(j=(u+1)/2,\ \delta=2m-u\). The nonminimizing range is \(j\le d\le m\), equivalently \(v=m-d\ge0,\ 2v<\delta\). The sign of \(v-2i\) determines the calculation. At equality both inducing fields must be considered. For \(v<2i\) a single interpolation treats both the field and the split algebra. We use the type, signed quadratic comparison, unramified lifting and marked comparison above.

\proofstep{1}{Compact support and error bounds}\hypertarget{proofstep:6213389}{}  The translated lower subgroup in Lemma~\ref{calcs:E4.40} has physical grade at least \(2(a-v)+\delta>m\). The error of the fractional linear change has grade \(2l+v\), which against \(AH\) gives at least \(2a+1+\delta-v\). In the dual cut the shift of \(C'\) has grade \(4v+l\ge a+v\). After multiplication by \(M^{-1}\) of order \(-2v\), the remaining first-column precision is \(a+v-2v=l\). This checks both domains including \(v=0\). In the dual insertion \(M_X^D\) need not be a block unit. Its inverse bounds follow by multiplying \(N_0^{-1}\) on the left of \(P(M^{-1})n_+(Q')\), giving exactly the four orders stated in Lemma~\ref{calcs:E4.40}. The only possible nonlinear error in the lower block has grade \(a+l\), killed against \(AH\) since \(\delta>2v\). For \(e=r+sZ\), the identity \(H Z H=\varpi H\) gives \(Z+BH-H E_0=U^{-1}Z'U\) and the residual difference of traces
\(\varpi^2(B_1-Q_1)s\,[B_1(r-1)-Q_0s]/N(e).\)
Its order is at least \(2+v+2\lfloor l/2\rfloor\ge a+1\). Thus the two angular domains and the conjugate integral in Lemma~\ref{calcs:E4.40} are correct. The column measure \(q^{-v}\) and determinant valuation \(-2v\) give the same normalization as Proposition~\ref{calc:270}. The even insertion and the JPSS sign leave precisely \eqref{eq:calculation-125}.

\proofstep{2}{Common inducing field for \(v\ge2i\)}\hypertarget{proofstep:6214696}{} Suppose that \(v\ge2i\).  The compact field of the test is \(P\) for \(v>2i\), by strict Hensel, and for equality it is either \(P\) or the other ramified field in the unramified quadratic compositum, by Lemma~\ref{calc:255q}. Both are actual inducing fields by the self-twist there. Over the common inducing field choose the near ratio midpoint
as in Proposition~\ref{calcs:E4.41} for \(d<L_0\).
At \(d=L_0\) use Proposition~\ref{calcs:E4.43} with \(w=i\).
Both ratios have height \(L_0\), so either orientation works. Choose \(\gamma\) a true raw midpoint by \eqref{calc:259d}, Proposition~\ref{calc:255aj}. The other difference is a true midpoint because the ratio \(\chi/\chi^\sigma\) is ordinary on \(U_P^{a-i}\) and \(d\le L_0\). At equality \(t_0=1\) in \eqref{eq:calculation-126}, so the
actual labels correspond on every principal unit. This suffices
even though the affine multiplication error on arbitrary
elements can have grade only \(2i\). The two distances have orders \(1+v-i,1+i\). For \(n=a-\lfloor v/2\rfloor\), \(n+v-i\ge a\), \(2n+v+1\ge m+2\). These suffice for the two denominator errors in Proposition~\ref{calcs:E4.41}. The product defect in the affine norm calculation has relative grade \(v\); at \(v=2i\) apply this bound to the increments \(B/Q,A/Q^2\), each of strictly positive order. The error is then in \(U_P^{2i+1}\). Thus the two individual high formulas give \eqref{eq:calculation-125} also at equality.

For the second field in the equality case take \(w=i\) in Proposition~\ref{calcs:E4.45}. The midpoint error descends modulo \(\pp_B^{1-i-n_c}\) by the fixed residues of the unramified involution. Its representative can retain order \(\ge1-i-A\), so both the original and the quotient midpoints are ordinary. We apply the preceding common-field argument over \(F_2\). The label comparison descends by norm on principal units, since \(2w+2t_0=2i+2\). For the angular comparison the matrix cross product has grade \(2a\) before pairing with \(Z'\) and \(2n+v+1=m+2\) for the omitted field product. This is norm descent of two character identities. The absolute root is evaluated over \(B\) by induction of a virtual representation of dimension zero. Its unramified label sign is trivial on the argument of order \(-2(c+i)\). Thus no sign is inferred from the square of a root.

\proofstep{3}{The interpolation for \(v<2i\)}\hypertarget{proofstep:6216886}{} Suppose instead that \(v<2i\).  Allow \(T'\) induced from \(P\) as well. In that case \(Z_*\) in Proposition~\ref{calcs:E4.48} is a pair of characters, both of height \(c=(d+L_0)/2\): the sum of their heights is \(d+L_0\), and a disparity would force the larger height to equal \(L_0\), impossible. We use the product algebra, the two true raw coefficients and the product of their characters. The lower variation used in \eqref{eq:calculation-139} and the final high comparison are now the products of the two scalar formulas. In both cases \(c>b=j\) even if \(j=L_0\). The arithmetic formulas require only these signed quadratic comparisons.

For \eqref{eq:calculation-137} the same argument works for a shift of any height \(\le L_0\), independently of \(v\). The shifted ratio of inducing conjugates still has height \(L_0\) since conjugating the shift gains \(i\) on unit increments. First realize the true shifted midpoint as compact coefficient by \eqref{calc:259d}. The ordinary and residual Tate grades in the variation are both at least \(a-i\), which is \(\lfloor L_0/2\rfloor+1\). Thus the inverse affine evaluation for \(\Delta_p\) follows from the two signed standard formulas even when the product defect is only of grade \(2i\). This proves the boundary identity used above without assuming multiplicativity of a proposed label.

In the moving integral \(n_0\ge a-i,\ k=m-b\ge2i\), whence \(n_0+k-i\ge a\), \(2n_0+k\ge 2a\). The difference of the two matrix traces after deleting denominators is exactly cancelled by the two \(QH_0\) terms. The conjugate angular phase contributes the same sign as the prefactor in \eqref{eq:calculation-139}. For the derivative interpolation the lower bound is \(2k-3i-v\ge1-i\). In \eqref{eq:calculation-141} the determinant error has order \(>2i\) because the matrix increment has order \(>i\), and the ordinary term uses \(2k_b\ge j\). For \eqref{eq:calculation-142} set \(x=X-\gamma\), so \(f_\gamma(X)=x(x+H)\). Multiplying the two quadratic factors and reducing by \(x(x+H)\) gives exactly the displayed values of \(\bar A,\bar B\); the difference \(2(n+n^\sigma)/f\) has order at least \(\delta-v>2i\). This verifies the substitution under \(\Delta\) with its absolute sign. All interpolation uses unramified norms of principal labels, including in the split algebra. Combining the two commuting determinants gives \eqref{eq:calculation-125} with the individual sign.
\end{proof}

\subsection{The split correspondence and the embedded construction}

\begin{proposition}[The full signed split correspondence]\label{calcs:E4.50}\label{calc:255bf}
Suppose the scalar-minimal quartic has unramified self-twist order one and Swan \(2m>2\), with \(m\) odd. In the notation of the minimizing quadratic test take
\(m\le u<2L_0,\qquad L_0=m-2i.\)
The corrected induction of Proposition~\ref{calc:255af}, Corollary~\ref{calc:255ag} gives a bijection on the indicated isomorphism classes, with inverse, preserving the determinant, duality and the signed standard and rank-two local factors, including on all scalar translates.
\end{proposition}
\begin{proof}
Indeed this interval forces \(m>4i\). The mark and the inverse on marked objects are those of Proposition~\ref{calc:255r}, Lemma~\ref{calc:255s}, Lemma~\ref{calc:255aa}--Corollary~\ref{calcs:E4.23}. The uniqueness and change of presentation in Propositions~\ref{calc:255ah}--\ref{calc:255aj} and scalar covariance Proposition~\ref{calc:255am} pass the prescription to classes and allow a scalar-minimal quartic and the full, possibly nonminimal, tensor test. The signed scalar tests and the minimizing quadratic tests are already included there. For all remaining quadratic tests of full depth \(t\ne m/2\) use Proposition~\ref{calc:255bd}, whose two compact expressions were computed in Proposition~\ref{calc:255as}, Proposition~\ref{calc:255bc}. At \(t=m/2\) the minimum ball has radius \((u-1)/2\) in the near-character height. Outside it write \(S(T,T')=m+d\) with the dual convention of Lemma~\ref{calc:255aw}. For \(j=(u+1)/2\le d<L_0\) apply Proposition~\ref{calc:255ax}. At \(d=L_0\), Lemma~\ref{calc:255q} gives the two possible fields. We apply Proposition~\ref{calcs:E4.43} over the common field
and Proposition~\ref{calc:255bb} over the companion, both
at \(w=i\). For \(d>L_0\) apply Proposition~\ref{calc:255be} in both cases, using the split calculation in Proposition~\ref{calcs:E4.49} when \(T'\) is induced from \(P\). The pair Swans already agree, and irreducible inputs of these unequal ranks have trivial pair \(L\)-factors. Thus equality of the individual constants gives the full factors. For other tests of rank at most two use multiplicativity as in
Lemma~\ref{rev-all-normalizations}. For a nongeneric quotient of
rank two both Langlands data are lines, so their two character
comparisons give the assertion by definition.
\end{proof}

\begin{proposition}[The embedded construction below the scalar Swan]\label{calcs:E4.51}\label{calc:255bg}
Let \(L_0=m-2i,\ a=(m+1)/2,\ h=(u-1)/2,\ j=h+1,\ k=\lceil j/2\rceil\) and \(\delta=2m-u\). Suppose \(m>4i,\ L_0<u<m\), with \(m,u\) odd. Then the correction \eqref{eq:calculation-113} gives the same marked inverse and descent to classes as in Proposition~\ref{calc:255aj}, Proposition~\ref{calc:255am}, preserving determinants, scalar standards, signed minimizing comparisons and all pair conductors.
\end{proposition}
\begin{proof}
Two small-grade points are relevant. One needs the correction on the recursive determinant group, which can be larger than \(U_P^{i+1}\), and the estimate \(j+2(a-i)\ge m+1\) in the presentation comparison of Proposition~\ref{calcs:E4.26} need not hold. We use the compact inverse \eqref{calc:269b} instead.

\proofstep{1}{Parametrizing the minimizing tests}\hypertarget{proofstep:6222427}{}  Here
\begin{equation*}
\fitmath{.987\linewidth}{a\ge2i+1,\quad h\le a-2,\quad j\le a-1,\quad
 L_0\ge a,\quad \delta>m>4i .}
\end{equation*}
We are in \eqref{calc:253b}. The two-height argument of Proposition~\ref{calc:255o}, Proposition~\ref{calc:255r} gives every minimizing test uniquely as \(T_\lambda=\Ind_{P/F}(\chi\lambda^{-1})\), with \(\Sw_P\lambda\le h\). In fact the other inducing constituent lies at height \(L_0>u/2\) and an irreducible restriction after twisting by \(\chi^{-1}\) would have depth at least \(L_0\). The inducing field stays \(P\), with the same least break \(i\), by the conjugate-ratio argument of Proposition~\ref{calcs:E4.26}. The identification \eqref{calc:259d} and the strict Hensel inequality in Proposition~\ref{calcs:E4.8} use \(m>4i,\ \delta>4i\). We obtain the true \(P\subset D\), \(s=z/f'(z)\), \(g=(\beta-\gamma)/s\) of \(D\)-order \(-u\); the inverse \(b=z+\varpi^a s g\) has the same Krasner bound \(\delta+2-2i>2(i+1)\), and no affine perturbation cancels the odd grade \(\delta+4\).

For the initial relative label and the full matrix recursion the estimates required in Lemma~\ref{calc:255s}, Lemma~\ref{calc:255aa} are, with \(d_0=\delta-2i\),
\begin{equation*}
\fitmath{.987\linewidth}{j+d_0=m+(\delta+1)/2-2i\ge m+1,\qquad
 2j+d_0=2m+1-2i,\qquad -2m+2j+2d_0=\delta+1-4i>0 .}
\end{equation*}
Thus both the ordinary relative law and its converse hold, and on the true \(P\)-linear factor one has exactly
\begin{equation}\label{eq:calculation-143}
\fitmath{.86\linewidth}{\Theta(1+X)=\chi_E(\det_P(1+X))\,
        \psi_F\tr_F((\beta-\gamma)X),
                 \qquad X\in\mathfrak B^j.}
\end{equation}
The remaining ordinary factor is \(1+\frP^{m+1}\). The field extensions and odd orientation use \eqref{calc:255a}, \eqref{calc:257a} as before. No negative deformation index \(u-m\) is used.

\proofstep{2}{Moving the mark}\hypertarget{proofstep:6224347}{}  For \(\Sw_P\lambda=c\le h\), choose a raw midpoint \(p\), putting \(\gamma'=\gamma-p\). The equality of the actual moved compact label with \(\chi\lambda^{-1}\Delta'\), \(\Delta'(A+B\gamma')=\Delta(A+B\gamma)\), follows by Lemma~\ref{calc:255ad}, Lemma~\ref{calc:255ac}: the relative displacement has order \(\ge m-h-i\), the multiplicative defect has order \(\ge m-h>2i\), and the common Tate-shell grade \(a-i\) exceeds \(h/2\). The displacement in \(D\) has grade strictly greater than that of \(\beta-\gamma\), since \(2h=u-1\). To use \eqref{eq:calculation-143} one needs \(\Omega=\Delta'/\Delta\) trivial on \(U_P^k\). Indeed for \(v=A+B\gamma\in U_P^k\) we have \(v_P(B\gamma)\ge k\) by opposite parity, so
\begin{equation*}
\fitmath{.987\linewidth}{v_P\left(\frac{v}{v-Bp}-1\right)\ge k+m-h-i
                         =m+1-i-\lfloor j/2\rfloor\ge2i+1.}
\end{equation*}
The last inequality follows from \(j\le(m-1)/2,\ m>4i\). Thus \eqref{eq:calculation-111} and Lemma~\ref{calcs:E4.20} prove the required triviality even if \(k\le i\). On the recursive group \(\tr_P X\) has order \(\ge k>h/2\), \(\det_P X\) order \(\ge j>h\). Consequently the determinant twist by \(\lambda\) cancels the coefficient change in \eqref{eq:calculation-143}, and \(\Omega\) makes no further change. The same type and oriented field character are valid at every moved presentation.

The absolute calculation of Proposition~\ref{calcs:E4.22} now applies. The conjugate quotient of \(\chi\lambda^{-1}\) has the indicated raw midpoint on \(U_P^{a-i}\) by forming the quotient on increments of order at least \(a\), as in Proposition~\ref{calcs:E4.8}. The two Mackey factors still use the strict inequalities \(h<u/2<L_0\). In the scalar calculation of Lemma~\ref{calc:255v} the relative shift grade is \(\ge m+1-2i\ge j\) and the last trace error has \(D\)-order \(\ge\delta+2-6i>2-2i\). For the correcting character the multiplicative-error norm lies in \(U_P^{\lceil\delta/2\rceil}\), the norm comparison at \(U_D^j\) lies in \(U_P^a\) by Lemma~\ref{calcs:E4.9}, and the moved polynomial discrepancy has relative order \(\ge(\delta+3)/2\). These are all beyond \(2i\). Thus \eqref{eq:calculation-113} works in both directions, including the determinant and the absolute sign at every mark. The compact formulas used here are \eqref{calc:257b}, \eqref{calc:262a} with their full field-label and orientation conventions.

\proofstep{3}{Descent with the smaller recursive grade}\hypertarget{proofstep:6226806}{}  Arithmetic separation Proposition~\ref{calc:255ai} needs only \(H=L_0-h\ge1\), \(u=2h+1\), and the full ball of variations of heights at most \(h\). Its low ordinary scalar threshold is \(\lfloor h/2\rfloor+1\le a-i\), so its prescribed low coefficients are also ordinary on the upper midpoint group. In particular its last odd-\(h\) polarization retains the bound \(2H-1>0\), and its label generation retains \(2L_0-u>0\).

For compact separation fix the same minimizing test and one ordinary presentation of it. The transport in \eqref{calc:269b} puts every candidate into this presentation. If their arithmetic class is the same, \eqref{calc:258a} and the already matched standards and central characters give identical \(\omega_\rho\) on \(F^\times\) and on every \(\gamma+C\), \(C\in F\). As in the proof of \eqref{calc:269b}, arguments with \(v_F C<0\) are realized by scalar midpoints, integral shifts use \(U_P^m\), and these arguments generate \(P^\times\) together with \(F^\times\). Thus the relative central characters agree. Applying \eqref{calc:263a} to the common signed minimum ball now recovers all lower twists, and Proposition~\ref{calcs:E2.8}, \eqref{calc:269b} identify the compact classes. The relative object here is the auxiliary \(\rho\) of \eqref{calc:258a}. No identification of it with the corrected \(R\) has been used.

In either direction the full minimum ball is common by \eqref{calc:248a}, \eqref{calc:249a} and the quadratic conductor comparison. Any new mark in it has the same least inducing break and field as above. Applying arithmetic separation to different choices for the same compact class and compact separation to different choices for the same arithmetic class proves independence of the mark and ordinary presentation. Existence on both sides follows from the marked construction and \eqref{calc:253b}, \eqref{calc:269b}. The scalar-orbit, additive-character and duality proof of Proposition~\ref{calcs:E4.30} uses only these signed minimizing tests, the determinant and separation, so it applies as well.
\end{proof}

\begin{proposition}[Common ordinary tests above the minimum]\label{calcs:E4.52}\label{calc:255bh}
Assume \(m=2a-1>4i\) and \(m-2i<u=2j-1<m\), and use the embedded split construction with its actual corrected field label. The individual signed comparison holds for every quadratic test satisfying \(S(T,T')=m+d\) and \(j\le d<a\).
\end{proposition}
\begin{proof}
Assume \(m=2a-1>4i,\ L_0=m-2i<u=2j-1<m\), and use the embedded split data and corrected label \eqref{eq:calculation-113}, with the quadratic character \(\chi_E=\chi\Delta\) at \(\gamma\). We prove the individual signed comparison for
\(S(T,T')=m+d,\qquad j\le d<a,\qquad v=m-d\ge a .\)
In particular \(2v<\delta=2m-u\). We use \(P=E\), the auxiliary quadratic \(L/E\) with generator \(Y_0\), and the ground-linear map \(\ell\) of \eqref{calc:254a}, \eqref{calc:255c}. Write \(Z=M_z,\ H=\varpi e_{12}\), and \(\psi_a(x)=\psi_F(\varpi^{-a}x)\).

\proofstep{1}{The two realizations of the test}\hypertarget{proofstep:6229824}{}  Here \(d<L_0\) since \(a\le L_0\). We use \(\chi'=\chi\lambda^{-1}\), \(\gamma'=\gamma-p_1\), \(z'=\varpi^a\gamma'\) and \(Q=(f_z-f_{z'})/\varpi\) from Proposition~\ref{calc:255ax}, where \(p_1\) is a true raw midpoint for \(\lambda\) of height \(d\). Then \(v_E Q(z)=v\) and the true label is \(\Lambda'=\chi'\Delta'\), with \(\Delta'\) obtained by affine transport. Indeed the two-height choice and the proof of Lemma~\ref{calc:255ac} through rank-two converse use only \(v\ge2i+1,\ d\le2(a-i)-2\). The companion \(Z'=Z+Q(Z)H\) differs by grade \(v+1\ge a+1\), so the two extended quadratic groups coincide as in \eqref{calc:263a}, with identical ordinary laws. Write \(\Lambda'|_{M_{E^\times}}=\chi_E\alpha\) using the old field matrices, so \(\alpha\) kills \(U_E^a\). Then
\(c=Q(z)/(\varpi^{a-1}z)\)
is ordinary for \(\alpha\) on grade \(n=\lfloor d/2\rfloor+1\) at \(\psi_E^\circ\), and \(\alpha\) has height \(d\). Indeed the ordinary-choice calculation in Proposition~\ref{calcs:E4.41} evaluates \(\alpha^{-1}\) there at \(-c\). Its bounds \(n+v-i\ge a\) and \(2n+v\ge m+1\) still hold. The trace law at that step uses \(\chi\) on grade \(a\), where \(\gamma\) is ordinary, and \(\lambda\) on grade \(n\).

\proofstep{2}{Endpoint transport of the two labels}\hypertarget{proofstep:6231081}{}  Define the formal polynomial and matrices
\begin{equation*}
\fitmath{.987\linewidth}{R(W)=Q(W)^2-A(W)-Q(W)B(W),\qquad
       X_L=Y_0-Q(z),\quad X=\ell X_L=y-Q(b).}
\end{equation*}
Thus \(N_{L/E}X_L=R(z)\), and \(R(z')=-M\) in Lemma~\ref{calc:255aw}. We use \(C_L(X_L)\) for the character correction \(c(X_L)\) of \eqref{calc:255c}, to distinguish it from the scalar coefficient above. We claim
\begin{equation}\label{eq:calculation-144}
\fitmath{.86\linewidth}{\begin{aligned}
 \Lambda'(R(z'))&=(\chi_E\alpha)(R(z))\, C_L(X_L)
                         \psi_a(\varpi(2Q_1-B_1)),\\
 \Lambda'(Q(z'))&=(\chi_E\alpha)(Q(z))\,\psi_a(\varpi Q_1).
 \end{aligned}}
\end{equation}
Write \(Q,A,B\) for their values at \(Z\) in matrix expressions and \(\dot R\) for the formal derivative before evaluating. In the period-two filtration \(R(Z)\) shifts by \(2v\) since \(v_E B(z)\ge v+1\), \(v_E A(z)\ge2v+1\). The linear coefficient of \(R\) has grade at least \(2v-1\), its quadratic coefficient \(Q_1(Q_1-B_1)\) at least \(2v-2\). Consequently \(R(Z')R(Z)^{-1}-1\) has grade at least \(v\). The ordinary action computes the first left-to-old ratio in \eqref{eq:calculation-144} as
\begin{equation*}
\fitmath{.987\linewidth}{\psi_a\tr_F\big(Z'(R(Z')R(Z)^{-1}-1)\big)
   =\psi_a\tr_F\big(H Z Q\dot R(Z)/R(Z)\big).}
\end{equation*}
Indeed the quadratic remainder after division has grade at least \(2v\), and replacing the outside \(Z'\) by \(Z\) also costs grade \(\ge2v\). These errors are invisible since \(2v\ge2a\) with one more grade from \(Z\) in the first error and from \(Z'-Z\) in the second. Cyclicity combines the two first variations of the square. The same calculation for \(Q\) gives the second equality of \eqref{eq:calculation-144}, since \(\tr_F(HZ)=\varpi\).

For the remaining correction put
\begin{equation*}
\fitmath{.987\linewidth}{Y=\begin{pmatrix}0&A\\1&B\end{pmatrix},\qquad
 C=\begin{pmatrix}-Q_1&A_1\\0&B_1-Q_1\end{pmatrix}.}
\end{equation*}
On the four basis vectors of \eqref{calc:254a} one has exactly
\(\widetilde M_{X_L}-M_{X_L}=Y\diag(H,H) C.\)
In fact the discrepancy for \(Y_0\) is supported on the last vector and is \(\varpi y(A_1+B_1 y)\), and the discrepancy for \(Q(z)\) is \(Q_1Y\diag(H,H)\). In \eqref{calc:255c} replace the outside matrix of \(b\) by \(\diag(Z,Z)\): the discarded normalized trace pairs orders \(-u,\delta\), of positive sum by \(u<m\). Cycling the trace, use \(M_{X_L}^{-1}Y=1+Q M_{X_L}^{-1}\) and \(\tr_E(C\operatorname{adj} M_{X_L})=\dot R(Z)\) to get
\begin{equation*}
\fitmath{.987\linewidth}{C_L(X_L)=
 \psi_a\tr_F\big(HZ(B_1-2Q_1+Q\dot R(Z)/R(Z))\big).}
\end{equation*}
This proves \eqref{eq:calculation-144}.

\proofstep{3}{Division of the two compact roots}\hypertarget{proofstep:6233886}{}  Let \(I\) be \eqref{calc:267c} for \(\alpha,c\). The last phase calculation of \eqref{calc:267a}, before absorbing the upper scalar factor, is exactly
\begin{equation*}
\fitmath{.987\linewidth}{\xi_0(\varpi^{-m}X_L)^{-1}\alpha(\varpi^{-2m}R(z))
                    \psi_a(\varpi B_1)\,\overline I/I .}
\end{equation*}
Here \(\varpi^{-m}X_L=\gamma(G-c)\), \(\psi_E^\circ(\Tr G)=\psi_a(\varpi B_1)\), and \(\overline I/I=\alpha(c)^{-2}w_E(\alpha^{-1},\psi_E^\circ)^2\). By \eqref{calc:255c} and \eqref{eq:calculation-144} this is
\begin{equation*}
\fitmath{.987\linewidth}{\lambda_D(\varpi^{-m}X)^{-1}\Lambda'(\varpi^{-2m}R(z'))
                \psi_a(2\varpi(B_1-Q_1))\,\overline I/I .}
\end{equation*}
The compact equal-rank calculation of \eqref{calc:268b} at the trivial first variation uses only the common ordinary group and \(0<d<a\). Its square is \(\alpha(\gamma)^2 w_E(\alpha^{-1},\psi_E^\circ)^2\). By the second equality of \eqref{eq:calculation-144} and \(\varpi^{-m}Q(z)=\gamma c\), this square is
\begin{equation*}
\fitmath{.987\linewidth}{\psi_a(-2\varpi Q_1)\chi_E(\varpi^{-m}Q(z))^{-2}
             \Lambda'(\varpi^{-m}Q(z'))^2\,\overline I/I .}
\end{equation*}
Thus division gives precisely \eqref{eq:calculation-125} even in this range \(v\ge a\).

\proofstep{4}{Arithmetic quotient from scalar factors}\hypertarget{proofstep:6235211}{}  We apply the two upper scalar factors of Proposition~\ref{calcs:E4.41} with \(V=\beta-\gamma\) in the tower. Their heights \(d,L_0\) exceed \(u/2\), and the second raw midpoint \(\gamma-\gamma'^\sigma\) is valid since \(d\le2(a-i)-2\). Dividing by the quadratic pair square, matched by the rank-two theorem, gives
\begin{equation*}
\fitmath{.987\linewidth}{\psi_F(2\Tr_{D/F}V)\,
 \xi_{\rm corr}(\varpi^{-m}X)^{-1}\mu_1(H_1)^{-1}\mu_2(H_2)^{-1}}
\end{equation*}
with the notation of Proposition~\ref{calcs:E4.41}. The norm over \(L/E\) of the preimage of \(\varpi^{-m}X\) is \(\varpi^{-2m} R(z)\). Its normalized factor \(R(z)/Q(z)^2\) agrees with the affine transport of \(R(z')/Q(z')^2\) modulo \(U_E^v\) by the relative product error of Lemma~\ref{calcs:E4.19} and \(2v<\delta\). Since \(v>2i\), Lemma~\ref{calc:255ad} kills this error. The cancellation in Proposition~\ref{calcs:E4.41} now gives exactly
\begin{equation*}
\fitmath{.987\linewidth}{\psi_a(2\varpi B_1)\lambda_D(\varpi^{-m}X)^{-1}
                \chi_E(\varpi^{-m}Q(z))^2\Lambda'(R(z')/Q(z')^2).}
\end{equation*}
This is the compact quotient just proved. The common Swan is \(2m+2d\); the Euler factors are trivial and scaling uses matched determinants.

\proofstep{5}{Comparisons at the remaining test depths}\hypertarget{proofstep:6236473}{} We verify the remaining tests in Proposition~\ref{calc:255bg}.  We record how the same prescription works through every remaining depth. At all unequal depths use Proposition~\ref{calc:255as}, Proposition~\ref{calc:255bc} and Proposition~\ref{calc:255bd}. In Proposition~\ref{calcs:E4.47}, \(r=u/2<m/2\) only improves the bounds \(L>i,\ k>r/2,\ 2L+k>\max(t,m/2)\), and the moving character there has height at most \((u-1)/2\), covered by Proposition~\ref{calcs:E4.51}. The hypotheses on the auxiliary norm errors are \(\delta>4i,\ m-\lfloor r\rfloor>2i\).

At equal depth with \(a\le d<L_0\) we have \(2i<v<a,\ 2v<\delta\), so Lemma~\ref{calcs:E4.40}, Proposition~\ref{calcs:E4.41} apply without the common-group modification. We apply Proposition~\ref{calc:255az}, Proposition~\ref{calc:255bb} at \(d=L_0\) and for the two indicated inducing fields above this height. Here \eqref{calc:269b}, Proposition~\ref{calcs:E4.51} allow the simultaneous true midpoint presentation, \(v=2w\le2i<a\), the two high heights are at least \(L_0>u/2\), and the auxiliary increment bound is \((\delta+1)/2-2w\ge 2(i-w)+1\). The field exhaustion uses Lemma~\ref{calc:255q}'s distance formula at \(2i+2\), independent of the maximizing threshold there. For the remaining \(d>L_0\) use Proposition~\ref{calc:255be}: \(b=j\le a-1<L_0,\ k=m-b\ge a\ge2i+1\), and \(n_0\ge a-i\) still contains the supported angular shell. The shifted quadratic label now follows directly by Lemma~\ref{calcs:E4.19} through the rank-two converse. The interpolation bounds \(c>b,\ 2k-3i-v>-i,\ \delta-v>2i,\ 2\lfloor b/2\rfloor+2\ge j\) all hold. These verifications give an alternative proof in the overlap with \eqref{calc:305k}, using one norm correction on both sides of \(u=m\).

Consequently all induced split cases \(u<2(m-2i)\) have the full signed comparison and inverse: use \eqref{eq:calculation-95} for \(u<m\), with \eqref{calc:286a}, Proposition~\ref{calcs:E4.51}, Proposition~\ref{calc:255bh} available when \(m>4i\), and Proposition~\ref{calc:255bf} for \(u\ge m\). On the overlap both prescriptions preserve the determinant and
the signed values on the full minimum ball. The separation
argument of Proposition~\ref{calc:255ai} applies here by
Step~(3) of Proposition~\ref{calcs:E4.51}, which also gives
compact separation for the inverse.
\end{proof}

\chapter{Irreducible restriction and projective marks}\label{ch:nonsplit}

When restriction to the quadratic field remains irreducible,
Proposition~\ref{prop:fixedP} gives a quartic problem of odd Swan
conductor over that field. We determine which ordinary coefficient
and principal character descend to $F$. We then compare the choices
of inducing field and handle a primitive minimizing test by cubic
descent. This completes the proof of Proposition~\ref{prop:fixedmark}.

\section{The marked inverse when the restriction is irreducible}\label{app:F1}\runningguide{Part \thepart\quad\S\thesection\qquad The marked inverse when the restriction is irreducible}

Suppose first that the mark is induced and $2L<u$. For $u<m$,
variation over the first field recovers the ordinary polynomial.
For $u\ge m$ we also need the second field. Prescribing the
determinant over $F$ makes the two constructions agree on their
common domain.

\subsection{The two extensions and the compact involution}

\begin{proposition}[Separation of the two arithmetic extensions]\label{calcs:F1.1}
Let \(u>2L_0\) and let \(T=\Ind_{P/F}\chi\) be an induced minimizing test of Swan \(m\). Write \(\kappa=\kappa_{P/F}\), \(\zeta\) for the unramified quadratic character of \(F\), and \(P'/F\) for the ramified quadratic field with character \(\kappa\zeta\). There exists an induced test \(T'=\Ind_{P'/F}\chi'\) with
\begin{equation}\label{calc:306a}
\fitmath{.86\linewidth}{S(T,T')=m+L_0,\qquad S(Y,T')=2m+u,\qquad
       w_F((Y\kappa)\otimes (T')^\vee)=-w_F(Y\otimes(T')^\vee).}
\end{equation}
This applies to every pair of extensions of each fixed odd quartic \(Z\) in \eqref{calc:253c}, including when \(u\ge m\). The same \(T'\) works for the whole marked family.
\end{proposition}
\begin{proof}
Let \(F_2/F\) be unramified quadratic and \(L=PF_2=P'F_2\). Both \(P,P'\) have break \(i\). Write \(f\) for the automorphism of \(L/P\) and \(\sigma\) for that of \(L/F_2\), so \(f\sigma\) generates \(\Gal(L/P')\). Write \(\chi_L=\chi\circ N_{L/P}\). On \(U_L^{L_0+1}\) it is invariant under \(f\sigma\), since it is invariant under \(f\) and its conjugate ratio under \(\sigma\) has exact height \(L_0\) by \eqref{calc:241c} and the unramified norm. Its restriction therefore factors through the norm to \(U_{P'}^{L_0+1}\). To check this even in residue characteristic two, the norm-one units in \(U_L^k\) are \(t/(f\sigma)t\) with \(t\in U_L^k\): Hilbert 90 first gives \(t\in L^\times\); divide by a power of a \(P'\)-uniformizer, and descend the invariant residue of \(t\) modulo \(\pp_L^k\) to a unit of \(P'\). This last descent follows digit by digit in the unramified extension using the common uniformizer and Teichm\"uller digits. The norm onto \(U_{P'}^k\) is surjective by the residue trace on successive grades. Extend the resulting character to \((P')^\times\) as \(\chi'\). Its lift \(\chi'_L\) agrees with \(\chi_L\) on \(U_L^{L_0+1}\) and has height \(h_0=m-i>L_0\).

Both \(\chi'_L/\chi_L\) and \(\chi'_L/\chi_L^\sigma\) have exact height \(L_0\). If either had smaller height, applying \(f\sigma\), which fixes \(\chi'_L\) and interchanges the two reference characters, would force \(\chi_L/\chi_L^\sigma\) to have smaller height. Further \(\chi'_L/(\chi'_L)^\sigma\) has height \(L_0\): the change from \(\chi_L\) is a character of height \(\le L_0\), and the conjugate ratio of that change is trivial on grade \(L_0\), as conjugation gains \(i>0\) on principal-unit increments. Thus \(T'\) is an irreducible quadratic of Swan \(m\). Over \(F_2\) both tests are induced from \(L\), and their two Mackey characters have heights \(L_0,L_0\). Quadratic induction and invariance of Swan under unramified restriction give \(S(T,T')=2i+2L_0=m+L_0\). Since \(2L_0<u\), \eqref{calc:249a} gives the asserted common minimum. Finally \(T'\kappa=T'\zeta\) because \(T'\) is fixed by \(\kappa\zeta\). The unramified quadratic twist of the rank-eight pair changes its root by \(-1\): its Swan is odd, its inertia invariants vanish, and both the rank and the additive-conductor contribution are even. This proves \eqref{calc:306a}.

Equivalently the two ground extensions are classified by a pair of odd quartics. For each admissible \(Z\) over \(P\) keep one of the two unramified descents to \(P'\) of
\(Z|_{W_L}\,(\chi_L/\chi'_L).\)
The chosen descent is precisely \(Z'=Y|_{W_{P'}}(\chi')^{-1}\). Indeed the two extensions from \eqref{calc:253c} produce both possibilities, differing on \(P'\) by its unramified quadratic. By \eqref{calc:253c} at \(T'\), \(Z'\) is irreducible of odd Swan \(2L_0+u\), hence its unramified quadratic twist is distinct. Its restriction to \(L\) is still wild-irreducible, so cyclic descent has at most those two choices by Schur's lemma. Thus the pair recovers \(Y\) uniquely. All tests induced from either field now have a signed arithmetic formula from the corresponding odd quartic standard twist by \eqref{calc:253d}, \eqref{calc:240a}. The compact quartic is matched with the two signed profiles in Propositions~\ref{calcs:F1.18} and~\ref{calcs:F1.27}. Chapter~\ref{ch:signs} treats the individual comparison outside the two fields.
\end{proof}

\begin{proposition}[The compact involution at the irreducible boundary]\label{calcs:F1.2}
In \eqref{calc:306a} let \(\tau,\tau'\) be the quadratic correspondents of \(T,T'\). On any corresponding compact marked locus \(S(\Pi,\tau)=\min S(\Pi,-)=2m+u\), twisting by \(\kappa\) acts freely. It preserves the entire signed profile against tests induced from \(P\) and negates each minimizing signed value against a test induced from \(P'\). In particular
\begin{equation*}
\fitmath{.86\linewidth}{w_F((\Pi\kappa)\times(\tau')^\vee)=-w_F(\Pi\times(\tau')^\vee).}
\end{equation*}
At the first possible excess \(u=2L_0+1<m\) in
\eqref{calc:253c}, every minimizing quadratic test is
induced from exactly one of \(P,P'\).
\end{proposition}
\begin{proof}
Indeed the squared local quadratic comparison identifies \(S(\tau,\tau')=m+L_0\). Formula \eqref{calc:248a} gives \(S(\Pi,\tau')=2m+u\) since \(2L_0<u\). The same holds for the twist, since \(\tau\kappa=\tau\), and this twist preserves the minimum. Move \(\kappa\) to the test in the local Rankin--Selberg factor. Over \(P\) it fixes the test, whereas for an induction from \(P'\) it is exactly the unramified quadratic twist, by local rank-two scalar compatibility. Its sign at a minimizing pair is minus one by the odd conductor and even rank, and its Euler factor is one. The two compact classes are therefore distinct. This proves the compact separation directly.

For \(u<m\), the comparison of squares at any minimizing test induced from either of these fields reduces to explicitly specified lower-rank standard data. Write this test as \(A=\Ind_{P_a/F}\nu\), \(P_a=P\) or \(P'\), and its compact counterpart as \(\tau_\alpha\) by \eqref{calc:263a}. We use \(F_2,L\) of \eqref{calc:306a}, put \(E_2=EF_2\), and let \(R_\rho\) be the rank-two parameter of the compact relative representation in \eqref{calc:269b}. With all additive characters upstairs pulled back by trace, the respective squares of the normalized ground roots are
\begin{equation*}
\fitmath{.987\linewidth}{\begin{aligned}
   &-w_L\big(Z|_{W_L}(\chi_L/\nu_L)\big),\qquad
       \nu_L=\nu\circ N_{L/P_a},\\
   &-\omega_{\rho\alpha^{-1}}(\gamma)^{-2}\,
         w_{E_2}\big((R_\rho\alpha^{-1})|_{W_{E_2}}\big).
 \end{aligned}}
\end{equation*}
For the first identity, unramified quadratic induction over \(F\) multiplies the root by that of its unramified twist, with induction constant of eighth power one. Their product is minus the square by odd Swan. Over \(F_2\) the test is induced from \(L\), so \eqref{calc:253d} and its fourth-power induction normalization give the displayed value. For the second identity use \eqref{calc:263a} and rank-two standard comparison over \(E\), then unramified quadratic induction over \(E\). The relative twist still has odd Swan \(u\), its unramified twist again contributes a minus sign, and the induction constant has square one. This identifies the exact square test without choosing a quartic base-change map or asserting equality of the two expressions. Once the square comparison for \(T'\) and any matching \(P\)-profile have been established, there is a unique pairing of the two associated two-element orbits with the specified sign at \(T'\).

For \(2L_0<u<m\), put \(k=\lfloor(2L_0+u)/4\rfloor\), \(r=(u-1)/2\), \(Q=|k_F|\). In each of the two fields separately all the minimizing inductions are exactly the height-\(\le k\) changes of the inducing character in \eqref{calc:306a}. Indeed the associated odd quartic has nonintegral slope \((2L_0+u)/4\); twisting by a character of integer height \(h\) gives slope exactly the larger of the two. Induction adds \(4i\) to the Swan. Each inducing orbit is free of size two: the ratio of the original character with its conjugate has height \(L_0\), while the conjugate ratio of any change of height \(\le k<h_0=L_0+i\) is trivial on grade \(L_0\) by the gain of \(i\) on increments. The involution preserves the ball since \(k\ge L_0\). The two fields give disjoint sets of minimizing tests, since a test induced from both would be fixed by the unramified quadratic twist, impossible at odd Swan \(m\).

For a fixed central character of the tests, whenever its quotient with \(\det T\) is trivial on \(U_F^{\lceil(k+1)/2\rceil}\), each field contributes exactly \(Q^{\lceil k/2\rceil}\) distinct minimizing tests. The reference inducing character \(\chi'\) in \eqref{calc:306a} may be chosen with \(\det T'=\det T\): on \(F^\times\) prescribe \(\chi'|_{F^\times}=\zeta\chi|_{F^\times}\). This agrees with the prescribed deep character on the intersection by lifting its ground units through the norm of \(F_2/F\) at the same ground grade. At either field the prescribed scalar restriction then extends to a character of height \(\le k\) exactly under the given unit condition, by extension from the scalar subgroup of the truncated multiplicative group. The number of possible changes before dividing by the free involution is \([P^\times:F^\times U_P^{k+1}]=2Q^{\lceil k/2\rceil}\), from the valuation index and the odd principal-unit grades. The count is the same on \(P'\).

When \(u=2L_0+1<m\), we have \(k=r=L_0\). At each permissible central character, \eqref{calc:263a} and fixed-coefficient determination \eqref{calc:291b} give exactly \([E^\times:F^\times U_E^{r+1}]=2Q^{\lceil r/2\rceil}\) minimizing compact tests. Permissibility is precisely triviality of the scalar quotient on \(U_F^{\lceil(r+1)/2\rceil}\), by the same truncated-group argument. Local rank-two correspondence and \eqref{calc:248a}, \eqref{calc:249a} identify these with the arithmetic minimizing tests. The two disjoint sets counted above therefore exhaust the minimizing tests for every residue cardinality.
\end{proof}

\begin{lemma}[The ordinary midpoint at the irreducible boundary]\label{calcs:F1.3}
Let \(r=L_0=2c+1\) and \(u=2r+1<m=r+2i\). We use either of the two inducing fields as reference. For an inducing perturbation \(\chi\beta\) with \(\Sw\beta\le r\), let \(z\) be its normalized midpoint on \(U_P^{c+1}\), and let \(\alpha\) be the quotient of the compact labels in the common presentation. Then
\begin{equation}\label{calc:306f}
\fitmath{.86\linewidth}{\alpha(1+\ell t)=\psi_P^\circ\big((z+z^2/H)t\big)
                  \qquad(t\in\pp_P^{c+1}).}
\end{equation}
This law accounts for the full ordinary label group and separates the labels belonging to the two inducing fields.
\end{lemma}
\begin{proof}
The inequality \(2r+1<r+2i\) gives \(i\ge c+2\).
Denote the reference field by \(P\) and its inducing
character by \(\chi\). Write \(B,s,H,\ell\) as in \eqref{calc:296a}, where \(s=B/(B-B^\sigma)\), \(H=B/s^2\), and \(v_P H=-r\). The sign in \eqref{calc:306f} corresponds to
\(\chi\beta\). For \(\chi\beta^{-1}\) use \(-z\).
The compact midpoint is \(D_a(z+z^2/H)\), where the additive
dual transport \(D_a\) is defined by
\(\psi_E^\circ((D_a v)\ell t)=\psi_P^\circ(vt)\). This definition on the required additive quotients avoids any multiplicative precision assumption on the affine isometry at the boundary.

For a nonscalar increment first take \(t=aB\) with odd \(l=v_P(aB)\ge c+1\). Put \(C=1/a,\ h=v_Fa=(m+l)/2,\ M=2h-i=r+i+l\), and choose a ground scalar of height \(h\) with ordinary coefficient \(C\). The high character \(\vartheta=\chi\mu_P\) has Swan \(M>2r\). On \(U_P^{M-r}=U_P^{i+l}\) its phase is \(\psi_{\rm raw}((B+C)v)\psi_F(CN v)\): \(\chi\) is ordinary there, and both \(\Tr v\) and \(Nv\) have ground order \(>h/2\) by the different exponent \(i+1\). The norm phase is additive on this ideal since the high character is ordinary there. It vanishes on its intersection with \(\pp_P^{h+1}\). Additive duality supplies \(a_0\) with \(\psi_{\rm raw}(a_0v)=\psi_F(CNv)\) there and \(v_P(a_0/(B+C))\ge M-h=(r+l)/2>c\), taking zero if already trivial. Thus \(B+C+a_0\) has the true high raw midpoint class modulo relative grade \(r+1\). Tate's high-low formula evaluates the inverse standard variation at \(\beta(B+C+a_0)\). On the compact side the quadratic standard ratio at the common coefficient evaluates inversely at \(\alpha(\gamma+C)\), as in \eqref{calc:301f}. Multiply by the ground scalar \(a\), where the two label quotients agree, and substitute \(v=sz/(B+C)\) of order at least \(M-r\) in the trace pairing. This gives exactly
\begin{equation*}
\fitmath{.987\linewidth}{\alpha(1+a\gamma)=\beta(1+aB)
       \psi_F\!\left(\frac{aN(sz)}{N(1+aB)}\right).}
\end{equation*}
The denominator can be replaced by one: the initial ground order is at least \((l-r)/2\), and \(N(1+aB)-1\) has order at least \(\lceil l/2\rceil\), giving positive total order. To replace \(N(sz)\) by \(\Tr(s(sz)^2)\), put \(x=sz\) and use
\(\Tr(sx^2)-Nx=(x-x^\sigma)(sx-s^\sigma x^\sigma)\), since \(\Tr s=1\). Each conjugation difference gains at least \(i\), so the replacement after multiplication by \(a\) costs quadratic order at least \(l-r+i>0\). As \(B/H=s^2\), this is the asserted phase for \(aB\).

For a scalar \(t_0\) of quadratic order at least \(c+1\), the central restriction gives the required result: \(\Tr(s z^2/H)\) has quadratic order at least \(i-r\) by the difference-of-squares identity in \eqref{calc:301f} and \(v_P(2)\ge i\). Hence its product with \(t_0\) has positive order. For \(t=t_0+aB\) both summands are at the required grade by opposite parity. Factor off \(1+t_0\); the correction from replacing \(a/(1+t_0)\) by \(a\) in the phase has order at least \(2c+2-r>0\). This proves \eqref{calc:306f}.

In particular there is an explicit test for the inducing field of every minimizing test. Normalize its compact top midpoint digit in the \(P=P_1\) coordinates by \(H\) and \(D_1\), using the original reference \(T\). It comes from \(P\) exactly when that residue digit has absolute trace zero in \(k_F/\mathbf F_2\), and from \(P'\) exactly when it has trace one. Indeed writing \(z=Hy\), the full midpoint map in these coordinates is \(y\mapsto y+y^2\) on \(\OO_P/\pp_P^{c+1}\), which has characteristic two since \(v_P(2)\ge i\). On its maximal ideal this map is bijective by successive lifting. On the residue field its image is the absolute-trace-zero subgroup and its kernel is \(\{0,1\}\). Thus every permissible full midpoint in the first field has exactly two inducing midpoint preimages. To see the claimed criterion even for the full field labels at a fixed permissible ground central character, their compact top digits are uniformly distributed: \(F^\times\cap U_E^r\subset U_E^{r+1}\) since \(r\) is odd, so every top-grade character extends with trivial scalar restriction. Exactly half have trace zero. The count in Proposition~\ref{calcs:F1.2} gives precisely this many first-field labels and assigns the complement to \(P'\).
\end{proof}

\subsection{The relative central character and ramified restriction}

\begin{lemma}[A criterion for the relative central character]\label{calcs:F1.4}
Suppose \(0<u<m\), with \(u,m\) odd, and keep the marked compact presentation of \eqref{calc:258a} and \eqref{calc:263a}. The determinant and low signed standard responses admit a relative central character of height at most \((u-1)/2\) if and only if they are single valued on the centre quotient specified below and satisfy the determinant restriction, fractional-linear product law, and valuation relation in \eqref{calc:306v}. Such a character is unique. The norm and trace conditions for realizing it by a relative quadratic coefficient remain separate compatibility requirements.
\end{lemma}
\begin{proof}
Suppose \(0<u<m\) with \(u,m\) odd and use the marked compact presentation in \eqref{calc:258a}, \eqref{calc:263a}. Set \(k=(u-1)/2,\ d=m/2,\ \delta=\det Y/(\det T)^2\), and take \(G_Y(\nu)=w_F(T\nu)^2/w_F(Y\nu)\).

Here is an explicit arithmetic criterion for the putative relative central character. Put \(p_\gamma=\Tr_{E/F}\gamma,\ n_\gamma=N_{E/F}\gamma,\ \Gamma=G_Y(1)\), and
\begin{equation*}
\fitmath{.987\linewidth}{\mathcal B=\pp_F^{-\lfloor d\rfloor}/
              \pp_F^{\lceil(k+1-m)/2\rceil},\qquad t_C=1+C/\gamma .}
\end{equation*}
At low scalar tests demand that \(G_Y(\nu)/\Gamma=L(C)\) is single valued on \(\mathcal B\) for every allowable ordinary coefficient \(C\) of \(\nu\), with \(L(0)=1\). We use \(C=0\) for tame tests. Every nonintegral \(C\) in this ball is realized by extending its ordinary unit character. Then a central character \(\omega\) of height at most \(k\) satisfying the determinant and all these low standards exists exactly under the following identities, in addition to the single-valuedness just stated:
\begin{equation}\label{calc:306v}
\fitmath{.86\linewidth}{\begin{gathered}
 \delta|_{F^\times\cap U_E^{k+1}}=1, \qquad
 L(C)L(D)=\delta(1-CD/n_\gamma)
 L\!\left(\frac{C+D+(p_\gamma/n_\gamma)CD}{1-CD/n_\gamma}\right),\\
              \Gamma^2 L(-p_\gamma)=\delta(-n_\gamma).           
\end{gathered}}
\end{equation}
In the middle line use all representatives in the low ball. Such \(\omega\) is unique. In fact \(\mathcal B\) has cardinality
\[
 |k_F|^{\lfloor m/2\rfloor+\lceil(k+1-m)/2\rceil}
       =|k_F|^{\lceil k/2\rceil}.
\]
This is \(|k_F|^{c+1}\) when \(k=m-2i=2c+1\). The quadratic norm and trace requirements for a relative representative remain separate compatibility checks on this unique character.

Indeed \(v_E\gamma=-m\) is odd. Every principal unit, up to a ground unit, has the form \(1+C/\gamma\) with \(v_F C\ge-\lfloor d\rfloor\), by writing it in the basis \(1,1/\gamma\) of opposite valuation parities. The classes of \(t_C\) modulo \(F^\times U_E^{k+1}\) are exactly the indicated classes of \(C\). When \(C-D\ne0\), the first nonzero digit of \(t_C/t_D-1\) is in odd degree \(m+2v_F(C-D)\), so it cannot be absorbed by a ground unit if this degree is at most \(k\). The relation \(t_Ct_D=(1-CD/n_\gamma)t_{C\boxplus D}\) follows by multiplying and using the quadratic equation for \(1/\gamma\). The scalar in parentheses is a unit, since \(m\) is odd. This proves that the middle identity gives precisely a character on the even-valuation subgroup of \(E^\times/U_E^{k+1}\) with the prescribed restriction to \(F^\times\). The remaining coset is generated by \(\gamma\), whose value must be \(\Gamma\). The relation \(\gamma^2t_{-p_\gamma}=-n_\gamma\) proves the last condition and exhausts all extension relations.

There is also a reciprocal form of the remaining individual upper standard equations. If \(h=\Sw\nu>d\) and \(C=C_\nu\), set \(C'=-n_\gamma/(C+p_\gamma)\), so \(v_F C'=h-m\). The equation for \(\nu\) after the low tests have been met becomes just
\(G_Y(\nu)=\delta(C+p_\gamma)\,L(C').\)
This follows from \(\gamma(\gamma+C)=(C+p_\gamma)(\gamma+C')\). In particular the predicted value on the entire upper band is computed using only the input determinant and the scalar factors in the low ball. The formula supplies a test for each remaining sign without a search over central characters.
\end{proof}

\begin{remark}[Normalization of ramified restriction]\label{calcs:F1.5}\label{calc:255te}
Write \(d=m/2\) and form the quadratic field
\(L=F(v),\qquad v^2=\varpi,\qquad \kappa=\kappa_{L/F}.\)
We use \(\kappa(1+4x)=\psi_F(x)\) on grade \(1-e\), \(\psi_L=\psi_F\Tr_{L/F}(\cdot/2)\), and mark the triples by \(v\mapsto\varpi,\ [c]\mapsto[c^2]\) from \(L\) to \(F\). In the two-coefficient formula we use the convention \(C^\dagger=\widehat C+2C\).
\end{remark}

\begin{lemma}[Transport of the full ordinary quadratic label]\label{calcs:F1.6}\label{calc:255th}
We use \(L=F(v)\), \(v^2=\varpi\), and the normalization of Remark~\ref{calc:255te}. If \(m=2a-1\) and \(m/2<2e\), the restriction of every odd-Swan quadratic parameter admits the marked transport described below on the entire ordinary field-label group. It preserves the normalized ordinary law and full character values, with multiplicative map \(I\) satisfying \(I|_{L^\times}=N_{L/F}\) and \(I(\gamma^\dagger)=\gamma(1+4\gamma)\).
\end{lemma}
\begin{proof}
Return to \(L=F(v), v^2=\varpi\) and the normalization in Remark~\ref{calc:255te}. Now suppose only
\(d=m/2<2e,\qquad m=2a-1,\qquad h=a-1 .\)
In particular this admits \(e<d\). Let \(T\) be any actual quadratic of odd Swan \(m\), with ordinary field \(E\), coefficient \(\gamma\), and field label \(\chi_E\). The different of \(L/F\) is generated by \(2v\), so its break is \(2e\). Since \(T\kappa\) has slope \(2e>d\), restriction stays irreducible by Frobenius reciprocity. Its slope stays \(d\) by the Herbrand function. Write \(E^\dagger,\gamma^\dagger\) for an ordinary presentation of this restriction. Put
\begin{equation*}
\fitmath{.987\linewidth}{p=\Tr\gamma,\quad n=N\gamma,\qquad
 D=1+4\gamma,\quad U=1+4p,\quad J=D/U .}
\end{equation*}
We use daggers also on \(p,n\). There is a marked length-\(a\) triple \(I\) from \(E^\dagger\) to \(E\), with fractional and multiplicative maps specified by
\begin{equation}\label{eq:calculation-145}
\fitmath{.86\linewidth}{I|_{L^\times}=N_{L/F},\qquad I(\gamma^\dagger)=\gamma D .}
\end{equation}
These are in the indicated quotients by \(U^a\). The normalized relative additive character of \eqref{calc:254b} transfers to \(\psi_E^\circ(J\,\cdot)\). For every \(\alpha\) trivial on \(U_E^a\), the restriction of the test of label \(\chi_E\alpha\) has coefficient \(\gamma^\dagger\) and relative label \(\alpha\circ I\). No inducing-field identification is required. This includes primitive \(T\).

\proofstep{1}{Norms of lifted linearizers}\hypertarget{proofstep:6261209}{}  Write \(N_0=N_{L/F},\ g=\lceil a/2\rceil\). The normalization in Remark~\ref{calc:255te} is possible since \(x\mapsto\kappa(1+4x)\) is additive on \(\pp_F^{1-e}\) and has conductor \(\pp_F\). For \(b\in\pp_L^{1-e}\), both \(N_0b\) and \(\Tr_{L/F}(b/2)\) have order at least \(1-e\). Applying \(\kappa\) to \(N_0(1+2b)\) gives
\[
 \psi_F(N_0b)=\psi_F(-\Tr_{L/F}(b/2))=\psi_L(b),
\]
since twice either argument lies in \(\pp_F\).

For an ordinary coefficient \(C\) of height \(l<2e\) take
\(\widehat C\) by replacing \([c]\varpi^j\) in its expansion by
\([c^{1/2}]v^j\). Then \(v_F(N_0\widehat C-C)\ge e-l\) by the cross traces and \(N_0v=-\varpi\). For \(x\) of \(L\)-order at least \(q=\lfloor l/2\rfloor+1\), both \(\Tr_{L/F}x\) and \(N_0x\) have ground order at least \(q\). Since \(q-l\ge1-e\), the preceding identity gives
\[
 \psi_L(\widehat Cx)=\psi_F(CN_0x),\qquad
 \psi_L(2Cx)=\psi_F(C\Tr_{L/F}x).
\]
Thus the lifted linearizer is \(C^\dagger=\widehat C+2C\), and
\begin{equation}\label{eq:calculation-146}
\fitmath{.86\linewidth}{N_0 C^\dagger\equiv C+4C^2
                        \pmod{\pp_F^{-\lfloor l/2\rfloor}} .}
\end{equation}
Indeed the remaining cross term \(2C\Tr\widehat C\) has order \(\ge2e-l-\lfloor l/2\rfloor\). The norm estimate is unchanged by an ordinary ambiguity of \(L\)-order \(\ge-\lfloor l/2\rfloor\), by the norm and the trace bound \(e+\lceil v_L(x)/2\rceil\). This applies also to a linearizer of any character of height \(\le h\) on grade \(g\) using \(h\) as bound, since \(1-g=-\lfloor h/2\rfloor\).

The determinants have these ordinary coefficients \(p,p^\dagger\), by their ordinary matrix laws. Consequently
\begin{equation}\label{eq:calculation-147}
\fitmath{.86\linewidth}{\begin{aligned}
        N_0 p^\dagger&\equiv \Tr(\gamma D)
                                      \pmod{\pp_F^{1-g}},\\
        N_0 n^\dagger&\equiv n(1+4p+16n) \pmod{\,n\pp_F^g}.
 \end{aligned}}
\end{equation}
In the first line the omitted \(8n\) has order \(3e-m\ge1-g\). For the second line take every ground \(\mu\) of height \(\le g-1<d/2\). The low variation of the quadratic standard is inverse evaluation at \(n\), and the corresponding lifted ratio uses \(n^\dagger\). Induction and scaling contribute the extra variation at \(T\kappa\) and \(\mu(1/4)^2\). The former is \(\mu(N(\gamma+1/4))^{-1}\): at height \(2e\) the shift has coefficient \(1/4\). In the period-two chain the Fourier coset for \(T\kappa\) on grade \(2e+1\) is \((\gamma+1/4)(1+\frP_2^{2e})\). The determinants of its principal factor lie in \(U_F^e\), killed by \(\mu\) since \(g-1<e\). Thus the middle integral is unchanged. This gives the second congruence by variation of \(\mu\).

\proofstep{2}{Transport of the filtered ring triple}\hypertarget{proofstep:6263116}{}  On corresponding filtered quotients take \(x_0+x_1\gamma^\dagger\) to \(N_0x_0+(N_0x_1)\gamma D\). For \(N_0\) the additive discrepancy at orders \(\ge l\) has order \(\ge l+e\) by the trace of the cross product, giving relative precision \(2e\ge a\) in the quadratic coordinates. The two basis weights are distinct modulo two. By \eqref{eq:calculation-147} the multiplication discrepancy in the quadratic relation has relative precision \(\ge\min(2g,2(1-g)+m)\ge a\); all other products inherit this estimate. The map preserves each filtration and is bijective on successive residues by Frobenius. Applied on orders zero and one with errors of orders \(a,a+1\), respectively, it gives the stated ring and ideal module, with their structure map. Its multiplicative map is \eqref{eq:calculation-145}, including on uniformizers. This argument uses relative precision on products, without assuming a ground ring isomorphism of length \(a\).

For additive transport write \(x^\dagger=b+c/\gamma^\dagger\) of order \(\ge1-a\). Formula \eqref{calc:254b} gives \(\psi_{E^\dagger}^\circ(x^\dagger)=\psi_L(b)\), with \(v_L b\ge1-g\ge1-e\) (here \(\psi_L\) is the normalized character). Thus \(\psi_L(b)=\psi_F(N_0b)\) by the marked norm window. On the other side
\begin{equation*}
\fitmath{.987\linewidth}{\psi_E^\circ\big(J(N_0 b+N_0 c/(\gamma D))\big)=\psi_F(N_0b)}
\end{equation*}
since \(D=1+4p-4n/\gamma\). This proves the precise additive claim.

\proofstep{3}{Actual rank-two restriction}\hypertarget{proofstep:6264581}{}  For a scalar \(\mu\) of height \(\le h\) with \(C\) as above, use \(C=0\) at tame height. On the ordinary group of \(\kappa\) we can take \(1/4+C\) for \(\kappa\mu\). Then \eqref{eq:calculation-145}, \eqref{eq:calculation-146} give
\begin{equation}\label{eq:calculation-148}
\fitmath{.86\linewidth}{I(\gamma^\dagger+C^\dagger)
   \equiv \gamma D+C+4C^2
   \equiv 4(\gamma+C)(\gamma+1/4+C) \pmod{U_E^a}}
\end{equation}
in relative notation. The first error gains at least \(m-2\lfloor h/2\rfloor\ge a\); the second omitted term \(8\gamma C\) gains at least \(6e-2h\ge a\). For the actual two quadratic labels the ground standard ratio at \(\mu\) is \(\alpha(\gamma+C)^{-1}\), and at \(\kappa\mu\) the other branch gives \(\alpha(\gamma+1/4+C)^{-1}\). Quadratic induction of the ratio and the additive rescaling give precisely the inverse \(\alpha\)-value at the last expression in \eqref{eq:calculation-148}. The proposed label over \(L\) therefore gives all bounded standard ratios. Its centre is correct by \eqref{eq:calculation-145}, and these norm-lifted scalars exhaust the required heights by the Weil quotient below \(2e\). Both tests have Swan \(m\), so the ratios give equality of full standard factors for every twist of height \(<a\) by unequal slopes. Proposition~\ref{calcs:E2.8} identifies the test. This proves the whole transport simultaneously.
\end{proof}

\subsection{Separation and polynomial reciprocity}

\begin{lemma}[Separation of individual high partners]\label{calcs:F1.7}\label{calc:255tj}
Let \(F\) be dyadic of absolute ramification index \(e\). Let \(Z\) be a virtual Weil input of dimension zero, determinant one, with all terms of breaks \(<b\), where \(b\) is an integer \(>e\). Let \(\lambda\) be any line of height \(b\). Denote by \(F_n\) the unramified extension of degree \(n\) and use the trace additive characters. Suppose for arbitrarily large odd \(n\) prime to any fixed auxiliary integer one has
\begin{equation}\label{eq:calculation-149}
\fitmath{.86\linewidth}{w_{F_n}(Z_n\chi)\,w_{F_n}(Z_n\lambda_n\chi)=1}
\end{equation}
for all characters for which both twists \(\chi,\lambda_n\chi\) have height \(b\). Then
\begin{equation}\label{eq:calculation-150}
\fitmath{.86\linewidth}{w_F(Z\xi)=1\qquad(\Sw\xi=b).}
\end{equation}
\end{lemma}
\begin{proof}
In fact the same conclusion holds in any fixed such base to which the hypothesis applies. One does not infer \eqref{eq:calculation-150} from the order of a Gaussian.

\proofstep{1}{A logarithmic family of scalar characters}\hypertarget{proofstep:6266928}{}  Fix a ground line \(\xi\) of height at most \(b\). Choose \(C_0\) of valuation \(-b\) giving the leading character of \(\lambda\) at conductor-one \(\psi_F\). On principal units use
\begin{equation*}
\fitmath{.987\linewidth}{\xi_n(x)\,\psi_{F_n}\big(C_0[z]\log x\big),
                       \qquad z\in k_n .}
\end{equation*}
Extend the logarithmic factor trivially on residue lifts and a uniformizer. The logarithm converges on all principal units. On grade \(b\) its nonlinear terms do not contribute, since \(b>e\). If \(a\) is the leading coefficient of \(\xi\) relative to \(C_0\) (zero at smaller height), the two possible leading coefficients of the family and its product with \(\lambda_n\) are \(z+a,z+a+1\). We prove that the first root, away from \(z=a\), is an additive trace phase of a polynomial in inverse powers of \(z+a\), allowing inverse Frobenius exponents, with zero constant at infinity. The second has the identical property at \(a+1\).

\proofstep{2}{Brauer induction for the scalar roots}\hypertarget{proofstep:6267920}{}  Step~1 of the proof of Lemma~\ref{lem:loc-signed-descent} writes
\(Z\) as an integral sum of \(\Ind_{M/F}(\theta-1)\), with last
break of the normal closure \(<b\) and
\(\Sw_M\theta<H=\psi_{M/F}(b)\) in inverse Herbrand notation.
This keeps every unramified twist inside the induced differences,
so \(\prod\theta|_{F^\times}^{\,\pm1}=\det Z=1\) exactly by transfer.
Take \(n\) prime to the orders of the auxiliary finite groups. The same inductions restrict to \(M_n=MF_n\), with the field characters norm lifted. In the following use raw additive characters on \(M,M_n\), by trace. Write \(\rho\) for the norm pullback of the varying line. It has height \(H\). Let \(c\) be an ordinary raw linearizer for it on grade \(\lfloor H/2\rfloor+1\); let \(l\in M\) be an ordinary linearizer for \(\theta\) on grade \(\lceil H/2\rceil\), valid also after unramified lift. Then exactly
\begin{equation}\label{eq:calculation-151}
\fitmath{.86\linewidth}{\frac{w_{M_n}(\rho\theta_n)}{w_{M_n}(\rho)}
         =\psi_{M_n}(l)\,\theta_n(c+l)^{-1}\rho(1+l/c)^{-1}.}
\end{equation}
Indeed the two ordinary Tate shells are at \(c,c+l\), with the same valuation. The surviving unit lattice is of grade \(\lceil H/2\rceil\); even when \(H\) is even the change in the additive summand is precisely canceled there by the ordinary \(\theta_n\). This proves \eqref{eq:calculation-151} with the full middle digit. In virtual rank zero there is no induction constant.

\proofstep{3}{Form of the linearizer}\hypertarget{proofstep:6269713}{}  It can be chosen, uniformly for all sufficiently large such \(n\), as
\begin{equation}\label{eq:calculation-152}
\fitmath{.86\linewidth}{c=c_\xi+C_0[z]+\sum_{j\ge1} c_j[z^{1/2^j}],
       \qquad v_M(c_j)>v_MC_0,\quad c_\xi/C_0\equiv a
                                             \pmod{\pp_M}.}
\end{equation}
The sum is finite and \(c_\xi,c_j\in M\). For the fixed line take its pullback linearized on the given lattice. Its unramified norm lift has the same law. For the varying factor the logarithm of the norm is the trace of the logarithm, so its unit phase is exactly \(\psi_{M_n}(C_0[z]\log(1+x))\). It is additive in \(x\) on the indicated lattice because the pulled character has height at most \(H\). The leading raw coefficient is \(C_0[z]\): on grade \(H\) the relative norm has linear leading trace and the trace surjects onto grade \(b\). To see this also for nonnormal \(M/F\), write \(r=e(M/F)\)
and let \(d\) be the different exponent. On the last affine interval
\(H=rb-(d-r+1)\), by the Galois different formula applied to
the normal closure over both fields and transitivity of the different.
For any positive integer \(b\) strictly above all breaks
of the normal closure, trace duality gives
\[
 \Tr_{M/F}(\pp_M^i)=\pp_F^{\lfloor(i+d)/r\rfloor},\qquad
 H+d=rb+r-1 .
\]
Thus the trace maps grade \(H\) onto grade \(b\). We claim
\[
 N_{M/F}(1+x)\equiv 1+\Tr_{M/F}x\bmod\pp_F^{b+1}
                         \qquad (v_M(x)\ge H).
\]
For an unramified step this follows from \(H=b>0\).
For a totally ramified cyclic step of prime degree \(r\), with
break \(t\) (zero in the tame case), \(H=b+(r-1)(b-t)>b\).
For \(2\le i<r\) the \(i\)-subsets of conjugates have free cyclic
orbits. Each orbit contributes the trace of a product of valuation
at least \(iH\), hence has valuation at least \(b+1\).
The last term has valuation at least \(H\).

For a Galois extension compose these graded maps along a cyclic
prime tower, available by solvability. Herbrand transitivity puts
each intermediate index above the remaining breaks, and each is
integral by the affine formula. For a normal closure \(P\) of
\(M/F\), write \(H_P=\psi_{P/F}(b)\). The Galois calculation for
\(P/M\) lifts \(1+x\) to a norm of \(1+y\) with
\(v_P(y)\ge H_P\). Indeed solve successively on grades
\(H,H+1,\ldots\) by the surjective traces and take the convergent
product of the lifts. Thus \(x\equiv\Tr_{P/M}y\bmod\pp_M^{H+1}\).
Use the calculation for \(P/F\) and trace transitivity to obtain the
claim. This proves the asserted leading coefficient of \(c_\xi\)
as well, and the argument is unchanged by the unramified lifts.

For precision in \eqref{eq:calculation-152}, take a basis of the increment lattice over the integers of the maximal unramified subfield \(M_0\). On each basis direction \(X[x]\), \(x\) in the residue field of \(M_n\), the part after subtracting \(C_0[z]X[x]\) gives, on taking the additive trace to the unramified subfield, the phase of
\begin{equation*}
\fitmath{.987\linewidth}{\sum_{l'\ge2} B_{l'}[z][x]^{l'}}
\end{equation*}
with \(B_{l'}\in M_0\), under the absolute unramified trace and the standard character of \(\mathbf Q_2\). The fixed additive normalizer is included in \(B_{l'}\). This is finite modulo integers by convergence, uniformly in \(n\). Additivity in the increment means the same phase has a linear expression \(B(z)[x]\) under that trace. Expand the trace as the sum of the Frobenius conjugates. Multiply the congruence modulo integers by \([x]^{-1}\) and sum over all nonzero \(x\). Orthogonality and the odd order of the unit residues select exactly \(l'=2^j\), with coefficient \(\operatorname{Frob}^{-j}(B_{2^j}[z])\): for bounded \(l'\) and sufficiently large residue degree these are the only exponents in the orbit of one. The linear expression contributes \(B(z)\) modulo integers. Trace duality in the fixed basis now gives \eqref{eq:calculation-152}. For the strict valuations, the correction vanishes on grade \(H\) for all \(z\). Its representative therefore has valuation \(>v_MC_0\) there in the dual sense. Combine equal powers first; a nonzero lower or equal digit would give a nonzero polynomial in inverse Frobenius powers vanishing on arbitrarily large residue extensions. This proves the strict bounds. The proof does not replace the logarithm by its linear term on the half-height lattice.

\proofstep{4}{The pole at \(z+a=0\)}\hypertarget{proofstep:6272775}{}  In the product of \eqref{eq:calculation-151} remove the same ground factor \(C_0[z+a]\) from every \(c+l\) in the \(\theta_n\)-terms. These factors cancel by \(\prod \theta|_{F^\times}^{\,\pm1}=\det Z=1\), with multiplicities. Put \(y=z+a\). To arbitrary fixed precision \([z]\) is a polynomial in \([y^{1/2^j}]\) with leading term \([y]\) and all other exponents strictly less than one, including a possible constant: raise \([y^{1/2^j}]-[a^{1/2^j}]\) to the power \(2^j\) for large \(j\). Its intermediate binomial coefficients vanish in the residue field. The same construction works for the other powers. Hence \(c/(C_0[y])\) and \((c+l)/(C_0[y])\) are one plus polynomials of strictly negative exponents with coefficients in the maximal ideal, to the required precision. Inverses use finite geometric expansions. For \(\rho(1+l/c)\) the fixed character sees just such a principal unit. Its varying logarithmic factor is the phase at
\(C_0[z]\log(1+l/c).\)
Here \(l/c\) begins at exponent \(-1\), with leading coefficient \(l/C_0\), and has strictly positive valuation. The only constant in this last expression is \(l\), which cancels the prefactor of \eqref{eq:calculation-151}. Thus no constant or positive exponent remains. All approximations can be taken to a fixed arbitrarily high precision before finitely many divisions, uniformly for unit \(y\).

For clarity any fixed field character \(\vartheta\) evaluated by unramified norm at a principal unit of this polynomial form gives an additive trace of a polynomial of the same strictly negative kind. Write the unit as \(1+\sum_{j=1}^s a_j T^j\) evaluated at \(T=\varpi_M\), with coefficients integral polynomials in the indicated powers and \(s\) at least the character height. On the group of such truncated series modulo \(T^{s+1}\), evaluation followed by \(\vartheta\) is a character. The formal logarithm identifies this group with an additive lattice in \(M^s\): it is an open compact subgroup by the finite logarithm and exponential in the nilpotent ideal. Extend the character by additive duality to a linear trace functional there. Formal logarithm takes the product of conjugate series to the trace, and evaluation modulo \(U_M^{s+1}\) commutes with this product. This proves the assertion without an ordinary logarithm isomorphism on shallow field units. Finally traces from \(M_n\) to \(F_n\) on coefficients are the ground traces, since \(z\in k_n\) and the extensions are disjoint. All phases are thus absolute unramified trace phases of the required polynomials.

\proofstep{5}{Separating positive and negative Laurent powers}\hypertarget{proofstep:6275359}{}  Make the substitution \(u=(z+a)/(z+a+1)\). Then \(1/(z+a)=1+1/u\) and \(1/(z+a+1)=1+u\) on residues. By the same Teichm\"uller approximation, and a common inverse Frobenius substitution if needed, the first phase uses only nonpositive Laurent powers of \([u]\) and the second only nonnegative ones. Their values at \(u=1\) are individually one. The product is one on every other nonzero \(u\) by \eqref{eq:calculation-149}. Expand the additive traces to \(\mathbf Q_2\) as above. The two sets of nonconstant exponents, multiplied by all powers of two, are disjoint modulo \(|k_n|-1\) for sufficiently large \(n\). Indeed the positive exponents have bounded binary weight under cyclic rotation, and the negatives have complementary, unbounded weight. Neither set contains zero. Orthogonality on the Teichm\"uller units implies that the sum of coefficients in each nonconstant frequency class is integral. Thus each phase separately is constant in \(u\), and is one at \(u=1\). If \(\xi\) has height \(b\), specialize its branch at \(z=0\), which is regular there even if the other branch is singular. This yields \(w_{F_n}(Z_n\xi_n)=1\). It is the \(n\)-th power of the ground value by unramified induction, since the virtual rank and conductor are zero. The ground value is two-primary by \eqref{eq:calculation-151} and cancellation of the common leading argument (or \cite[4.2]{DeligneHenniart}). This proves \eqref{eq:calculation-150}.
\end{proof}

\begin{lemma}[Polynomial reciprocity through wild quadratic restriction]\label{calcs:F1.8}\label{calc:255to}
We use the weighted wild quadratic change of variables \(X+4X^2=Y^2\) with odd \(0<h<2e\), and the monic polynomials and norm-compatible lifts specified below. Their signed endpoint evaluations satisfy the reciprocity
identity \eqref{eq:calculation-154} with the contour correction
\(C(P,Q)\) of \eqref{eq:calculation-153}. The identity allows repeated roots and collisions and imposes no low-contact hypothesis. It concerns the outer residue; the two interacting type-character evaluations require their separate local formulas.
\end{lemma}
\begin{proof}
The two curves used in this calculation have coordinates \(X\) over \(F\) and \(Y\) over \(L=F(v),\ v^2=\varpi\), with the normalizations of Remark~\ref{calc:255te}, Lemma~\ref{calc:255th}. Write \(e=e_F\). Fix an odd integer \(0<h<2e\) and give \(X,Y\) order \(-h\) in their respective fields. Put
\begin{equation*}
\fitmath{.987\linewidth}{\phi(X)=X+4X^2,\qquad x(Y)+4x(Y)^2=Y^2,\quad x(0)=0 .}
\end{equation*}
The inverse series converges with these weights. The residue below is the coefficient of degree \(-1\) in the Laurent expansion on the outer boundary of the disc of order \(-h\), expanding a monic polynomial inverse from its leading term. Equivalently it is the sum of the finite residues inside, using the convergent series for the analytic factors. For \(g(Y)\) put
\begin{equation*}
\fitmath{.987\linewidth}{\mathcal{N}g(X)=\big[g(Y)\overline{g}(Y)\big]_{\rm even,\;Y^2=\phi(X)} ,}
\end{equation*}
where the bar conjugates the coefficients over \(F\), and the even part selects the even powers before substitution. The odd coefficients of the product gain at least \(e\) in ground order from the trace. Thus on normalized polynomials this operation is multiplicative to precision \(2e\); to precision \(e\) it just applies \(N_0=N_{L/F}\) to each coefficient and substitutes \(\phi(X)\) for \(Y\). In precision statements a normalized monic of degree \(n\) has the power \(\varpi^{nh}\) or \(v^{nh}\) extracted by multiplication and the variable scaled accordingly.

Take monics \(P,Q\) of degrees \(n,s\) with roots \(A_i,B_j\) of orders at least \(-h\), counted with multiplicities. Define
\begin{equation*}
\fitmath{.987\linewidth}{p=P\prod_i(1+4(X-A_i)),\qquad q=Q\prod_j(1+4(X-B_j)).}
\end{equation*}
Take any monics \(P^\dagger,Q^\dagger\) of the same degrees
and bounds such that, to relative precision \(e\),
\[
  \mathcal{N}P^\dagger\equiv p,\qquad \mathcal{N}Q^\dagger\equiv q.
\]
Write \(A_i^\dagger,B_j^\dagger\) for their roots. Equivalently the normed coefficients agree through that precision with the monics at \(\phi(A_i),\phi(B_j)\): the difference of the two linear factors following \(X-A_i\) is \(8A_i\) of order \(\ge e\). Substitution of the normalized \(\phi\) is invertible modulo the precision by iteration. Put \(D_p=\mathcal{N}P^\dagger/p-1\) and similarly \(D_q\). Form the single ground phase
\begin{equation}\label{eq:calculation-153}
\fitmath{.86\linewidth}{\begin{aligned}
 C(P,Q)={}&\Res_X X
                 (D_p\,d\log q-D_q\,d\log p)\\
 &+\Tr_{L/F}\Res_Y
 x(Y)Y\,\frac{(P^\dagger)'(Y)(Q^\dagger)'(Y)}
                        {P^\dagger(Y)Q^\dagger(Y)}\,dY .
 \end{aligned}}
\end{equation}
All terms have order at least \(e-h\). Here and in the sign below, the trace of a residue is the ground trace, without division by two. Define \(S=\sum_{ij}(A_i-B_j)\), with \(S^\dagger\) defined in the same way. Then
\begin{equation}\label{eq:calculation-154}
\fitmath{.86\linewidth}{{\displaystyle
 \psi_L(S^\dagger)\psi_F(C(P,Q))=
 \kappa\!\left(\prod_{ij}(1+4(A_i-B_j))\right)
 \psi_F\!\left(2S-2\sum_{ij}\frac{B_j}{1+4(B_j-A_i)}\right).}}
\end{equation}
No denominator in \eqref{eq:calculation-153} requires separating \(P\) from \(Q\). In particular the identity holds at common roots and with inseparability in any initial form. The mixed residue cannot simply be dropped.

\proofstep{1}{Norm-lift comparison for scalar lines}\hypertarget{proofstep:6281118}{}  First let \(A,B\) have order \(-h\) with distinct leading residues, and \(A^\dagger,B^\dagger\) satisfy the specified congruences. They are ordinary coefficients of the norm lifts of any lines with ordinary coefficients \(A,B\). Indeed \eqref{eq:calculation-146} for odd \(h<2e\) gives the congruence to \(\lceil h/2\rceil\), and the norm gives an injection on those angular digits. Write \(\lambda,\chi\) for the lines. The two expressions
\begin{equation*}
\fitmath{.987\linewidth}{T_A(q)=\Res_{A} X(D_q\,d\log p-D_p\,d\log q)
 +\Tr_{L/F}\Res_{A^\dagger}
 x(Y)Y\,d\log P^\dagger\, (Q^\dagger)'/Q^\dagger}
\end{equation*}
and \(T_B(p)\) with the roles interchanged satisfy
\begin{equation}\label{eq:calculation-155}
\fitmath{.86\linewidth}{\psi_F(T_A(q))=
 \lambda\big(N_0(A^\dagger-B^\dagger)/q(A)\big),
 \qquad
 \psi_F(T_B(p))=
 \chi\big(N_0(B^\dagger-A^\dagger)/p(B)\big).}
\end{equation}
For the first calculation put \(Z=\phi(A),\ Z'=N_0 A^\dagger\). We have
\(\mathcal{N}Q^\dagger(A)=Z+N_0 B^\dagger,\ \mathcal{N}P^\dagger(A)=Z+Z'\).
The second term of the first residue is
\(-A(Z+Z')q'(A)/q(A)\), with \(q'(A)\equiv1\) to precision \(e\).
The mixed trace equals, in the phase,
\(A(2Z'-\Tr_{L/F}(A^\dagger\bar B^\dagger))/q(A).\)
Indeed \(x(A^\dagger)\equiv A\) to relative ground precision \(e\), using \((A^\dagger)^2\equiv Z'\), and the norm denominator agrees with \(q(A)\) to the same relative precision. An error of that precision within the trace costs order \(\ge2e-h>0\). The sum gives exactly \(A(N_0(A^\dagger-B^\dagger)/q(A)-1)\) in the phase. This proves \eqref{eq:calculation-155}, since the quotient is ordinary. The two residues added or subtracted give the same sign, as their orders are \(\ge e-h>-e\).

Apply quadratic induction to the line \(\lambda/\chi\), dividing by the induction identity at one. At odd height \(h\) the low Tate root has its single ordinary value at \(A-B\); the lifted root uses \(A^\dagger-B^\dagger\). At the high twist by \(\kappa\), \eqref{eq:calculation-315} gives the ratio to \(w(\kappa)\) with coefficient \(1/4\). Scaling by \(1/2\) on \(L\) contributes \((\lambda/\chi)(1/4)\), cancelling the constant of the high argument. Thus
\begin{equation*}
\fitmath{.987\linewidth}{\psi_L(A^\dagger-B^\dagger)
 \frac{\chi(N_0(B^\dagger-A^\dagger))}
      {\lambda(N_0(A^\dagger-B^\dagger))}
 =
 \psi_F(2(A-B))\,\kappa(1+4(A-B))
       \frac{\chi((A-B)(1+4(A-B)))}{\lambda(q(A))}.}
\end{equation*}
The ratio of the last numerator argument to \(p(B)\) is \(1-2/(1+4(B-A))\), an ordinary unit for \(\chi\). Now \eqref{eq:calculation-155} gives precisely \eqref{eq:calculation-154}. By multiplicativity modulo order \(2e-h>0\) of the error calculation in \eqref{eq:calculation-153}, both sides multiply over all pairs of linear factors. This proves the identity whenever the normalized roots are units with pairwise distinct leading residues, with arbitrary higher digits, over every unramified extension.

\proofstep{2}{Collision regularity of the sign}\hypertarget{proofstep:6284157}{}  We detail this step to exclude a residual permutation sign. In the finite normalized coefficient digits needed in \eqref{eq:calculation-153}, \eqref{eq:calculation-154}, take all ground digits free and the upper digits from grade \(e\) on free. Those of grades \(<e\) are determined by the preceding coefficient prescription via inverse Frobenius. In both fields use a common sufficiently long length \(N>2h+2e\). This parametrization is polynomial after perfection over the residue field \(k\): the two length-\(e\) rings have characteristic two with their uniformizers as parameters. The ratio in \eqref{eq:calculation-154} is a sign of the form
\((-1)^{\Tr_{k'/\mathbf F_2} f}\)
for a fixed polynomial \(f\) in these digits and their inverse Frobenius powers over every finite extension \(k'/k\). Indeed all residues use only polynomial operations to a fixed precision by the expansions above. The additive terms have order \(\ge e-h\) on \(F\) or \(\ge-h\) on \(L\), so give signs. The principal-unit term uses the norm lift of \(\kappa\), and the finite formal logarithm argument of Lemma~\ref{calc:255tj} gives a trace polynomial in Teichm\"uller powers. To see explicitly that this gives the asserted binary form, expand to a sufficient finite precision at the maximal unramified field, move powers of two on exponent vectors onto the coefficients by trace Frobenius, and collect equal vectors. Twice the phase is integral for all extension degrees and all digits. Orthogonality on the Teichm\"uller tori for arbitrarily large degrees forces each collected nonconstant coefficient to be half-integral: distinct nonzero vectors with some odd coordinate have disjoint cyclic binary shifts for sufficiently large degrees and full orbit length. The constant is handled at zero by its ground trace. Reduction gives \(f\). The same argument works for any digit expressions here: truncated digit operations are polynomial after perfection by successive residue extraction, or the Teichm\"uller approximations of Lemma~\ref{calcs:F1.7}.

Pull back to root digits using the same free digits for each pair \(A_i,A_i^\dagger\) or \(B_j,B_j^\dagger\), and forming the monics. This map, on the open set of pairwise distinct nonzero ground leading digits, is the cover ordering the roots in the two lists. Indeed all other digits lift uniquely once that ordering is fixed by successive simple-root lifting; the prescribed low upper digits then coincide by the normed polynomial identity. The invariant function field is therefore exactly the perfected coefficient field, with group \(\mathfrak S_n\times\mathfrak S_s\).

The pulled-back polynomial has zero binary trace there over all finite extensions. Hence it is \(b^2-b\) for a polynomial in the perfected root digits. For example, vanishing extends first to all digits by specializing to a line through the specified point and a point in the open set over a sufficiently large extension. On that line all but boundedly many parameters have zero trace over all further extensions. Reducing exponents by Frobenius and using the additive polynomial sum bound, or Teichm\"uller orthogonality after clearing these exceptional points, gives zero trace everywhere on the line. For the latter argument, multiply the binary trace polynomial by the product of the exceptional linear factors. On the multiplicative group a trace polynomial supported on boundedly many points has Fourier coefficients satisfying the corresponding invertible recurrence; the bounded binary weights of its frequencies leave arbitrarily long consecutive gaps, forcing all coefficients zero. We use an odd degree extension to descend the value at the specified point. Full multivariable orthogonality now gives the assertion \(b^2-b\) by collecting vectors modulo doubling, including the trace-zero constant. For every permutation the change in \(b\) is a constant in \(\mathbf F_2\), zero by evaluation at the common origin of the root digits. Thus \(b\) descends to the perfected coefficient function field. It is integral over the perfected coefficient ring by its equation and that ring is integrally closed (use a common finite Frobenius level). It is therefore regular in all coefficient digits. This proves \eqref{eq:calculation-154} without a discriminant restriction. This identity computes the outer residue only; to use it on interacting type characters one still needs the two separate local evaluations.
\end{proof}

\begin{lemma}[Transfer of an ordinary field label in two variables]\label{calcs:F1.9}\label{calc:255tp}
Let \(L=F(v)\), \(v^2=\varpi\), with the normalization of Remark~\ref{calc:255te}, and let \(m\) be odd with \(d=m/2<2e_F\). In one variable, take a monic equation whose roots lie in the disc of weight \(-d\). In two variables, take matched equations with leading monomials \(X^2,U^2\), where \(X\) has weight \(-d\) and \(U\) has weight \(-2d+c\), \(0<c\le d/2\). Their upper equations have leading monomials \(Y^2,W^2\), under \(Y^2=X+4X^2\) and \(U=W^2\); \(Y,W\) have the same assigned weights in \(L\)-orders. Assume the equations agree with their projected norm lifts to relative ground precision \(e_F\), strict dominance of the leading monomials after arbitrarily small enlargements of the discs, and valuation bases of the indicated weights for the field algebras. Then the residue prescription in the proof gives a bijection of full field labels ordinary at \(X\) above order \(d/2\) with the corresponding labels ordinary at \(Y\). It is compatible with scalar norm restriction and is multiplicative on the indicated quotient algebras, including their degenerate specializations.
\end{lemma}
\begin{proof}
Here is a local character construction which permits a second, separately weighted equation. It will also be used on a degenerate algebra and on the quadratic tests. It does not require that the quartic field be a quadratic tower. Throughout this calculation \(d=m/2<2e\), with \(m\) odd. In one variable use \(X,Y\) of order \(-d\), and in two use also \(U,W\) of order \(w=-2d+c,\ 0<c\le d/2\). Orders are in the corresponding field, so in ground order \(Y,W\) have half these weights. Put \(X=x(Y), U=W^2\) when pulling ground expressions to the upper variables. The notation \(\Pi\) just in this calculation means extraction of the constant component in the basis of parity monomials in \(v,Y,W\) over \(F(X,U)\), with \(Y^2=\phi(X)\); omit \(W\) in one variable. We use
\(\mathcal{N}a^\dagger=\Pi(a^\dagger\bar a^\dagger).\)
It is multiplicative to precision \(2e\) as in Lemma~\ref{calc:255to}. A pair of expressions \(a,a^\dagger\) of assigned weight \(l\) is called matched if each has order at least \(l\) and \(\mathcal{N}a^\dagger-a\) has order at least \(l+e\). Equivalently \((a^\dagger)^2-a(x(Y),W^2)\) has that precision in ground order. This works also with a positive, negative or fractional assigned weight. Matching is preserved by sums of a common weight and products with weights added. In fact modulo the indicated precision the coefficient operation is the isomorphism of length \(e\) from Lemma~\ref{calc:255th}, and the variable operation is \(Y\mapsto\phi(X), W\mapsto U\).

We use matched equations \(p\) or \(r,p\) and their daggers. The required residue hypotheses are the following. In one variable take a monic with all roots in the weighted disc, allowing a unit analytic factor. In two variables take equations with respective leading monomials \(X^2,U^2\) of weights \(-2d,2w\), and \(Y^2,W^2\) on the other side. Here leading means strict dominance on slightly enlarging the radii, with arbitrarily small enlargements; in our uses the initial relations are quadratic in \(X\) and then \(U^2\) equal to an affine function of \(X\). We use the same convention for elimination of a monic linear equation. The residue at the equations is the complete-intersection residue, or equivalently coefficient extraction for the indicated leading monomials. In more detail, modulo any fixed powers of the equations, divide by the monic leading terms using the other terms as replacements. The replacements do not decrease weight, and terminate to each precision by strict dominance on a slightly enlarged disc. Normal forms are unique by monic division with relatively prime leading monomials (the two reductions of a common product agree by subtracting the product of the two tails). For a denominator supported on the equations, expand from the dominant terms and select the coefficient of the product of the inverse variables, with the variables and equations in the same order. Additional unit denominators are inverted first modulo sufficiently high powers of the equations. In particular the residue of a form of weight \(l\), including the differentials with their variable weights, has order at least \(l\). An inverse of weight \(-l\) in the quotient lifts with the same bound for the higher powers by finite geometric expansion. This gives the usual sum of local residues, by successive one-variable residues or deformation to simple zeros. The calculations with signs below are insensitive to reversing orientation.

Let \(g,g^\dagger\) be matched of weight \(l\), with inverses of weight \(-l\) in the two quotient algebras. Write \(D_a=\mathcal{N}a^\dagger/a-1\); it is calculated using the displayed analytic representatives before taking residues. If \({\bf p}\) is the ordered list of equations, put \(\Omega_{\bf p}=\bigwedge_i d\log p_i\), and let \(\Omega_{{\bf p},i}(g)\) replace just the \(i\)-th entry by \(g\). Define
\begin{equation}\label{eq:calculation-156}
\fitmath{.86\linewidth}{T_{\bf p}(g)=
 \Res_{\bf p} X\left(D_g\Omega_{\bf p}-
                     \sum_i D_{p_i}\Omega_{{\bf p},i}(g)\right)
       +\Tr_{L/F}\Res_{{\bf p}^\dagger}
                x(Y)\Big(\prod_j Y_j\Big)\mathcal{C}\,\prod_j dY_j .}
\end{equation}
Here \(Y_j\) are \(Y\) or \(Y,W\); in the second term only, letters for arguments denote their daggers. For \(a\) write \(a_i=\partial_i\log a,\ H_a=\partial_Y\partial_W\log a,\ J_{ab}=a_Y b_W-a_W b_Y\). The required mixed coefficient is
\begin{equation}\label{eq:calculation-157}
\fitmath{.86\linewidth}{\begin{array}{ll}
 \mathcal{C}=p_Y g_Y &\text{in one variable},\\
 \displaystyle \mathcal{C}=\sum_{\rm cyc(r,p,g)}
   \big(J_{rp}H_g+r_Yp_Y(g_W)^2+r_Wp_W(g_Y)^2\big)
                                               &\text{in two}.       
 \end{array}}
\end{equation}
It is symmetric to the precision in the trace. In particular \eqref{eq:calculation-157} uses only logarithmic derivatives. Both terms of \eqref{eq:calculation-156} have order \(\ge e-d\); in a term with a factor 2 or in the upper trace we may calculate modulo relative ground precision \(e\), since \(2e-d>0\). Thus in those terms the weighted calculation is in characteristic two, and \(x(Y)\) differentiates to zero. These conventions mean reduction after supplying the weights, so \(4X\) in \(\phi\) is retained.

For a field label \(\lambda\) ordinary at \(X\) on increments of order \(>d/2\) the prescription is
\begin{equation}\label{eq:calculation-158}
\fitmath{.86\linewidth}{\lambda^\dagger(g^\dagger)
                       =\lambda(g)\psi_F(T_{\bf p}(g)).}
\end{equation}
It is a character, ordinary at \(Y\) on the corresponding group, and gives a bijection of such labels. For the field assertion we use valuation bases of the indicated weights on both sides, so all nonzero elements and their inverses have representatives of the required weights. The identity of characters on matched pairs and the computations on principal units apply also in the indicated finite algebras. On scalars \eqref{eq:calculation-158} is the norm pullback.

\proofstep{1}{Mixed residues under quadratic transfer}\hypertarget{proofstep:6295949}{}  We give the verifications of \eqref{eq:calculation-156}--\eqref{eq:calculation-158}. In the characteristic-two calculations the following coefficient identity is useful:
\begin{equation}\label{eq:calculation-159}
\fitmath{.86\linewidth}{\Res_{X,U}\big(H\,\Pi b\,dX\,dU\big)
   =\tfrac12\Tr_{L/F}
     \Res_{Y,W}\big(YW\,H(x(Y),W^2)b\,dY\,dW\big).}
\end{equation}
The identity is used modulo the stated precision, and \(1/2\) of the trace denotes projection on the constant \(v\)-component. It follows by even extraction: the derivative of \(\phi\) is 1 to precision \(e\) in the weighted calculation. It applies to the paired local residues with denominators on the equations, since the pulled equations are the squares modulo that precision. Unit inverses can be taken by the preceding finite-power rule. There is the identical formula with just \(Y\).

Here is a verification of \eqref{eq:calculation-157} that also handles non-simple initial forms. At a simple zero of the upper equations momentarily take \(R=r,S=p\) as local coordinates, \(j_0=\det\partial(R,S)/\partial(Y,W)\), \(a=x(Y)YW j_0\). In these coordinates the local residue in the trace in \eqref{eq:calculation-156} is exactly
\begin{equation}\label{eq:calculation-160}
\fitmath{.86\linewidth}{a\,\partial_{RS}\log g+
           (\partial_R a)\partial_S\log g+
           (\partial_S a)\partial_R\log g}
\end{equation}
at zero, in characteristic two. Indeed extract degree \(RS\) in
\(a(R\partial_R\log g+S\partial_S\log g+RS\partial_{RS}\log g)\).
For a direct expansion in the original variables, multiply the parenthesis by \(j_0^2/(R^2 S^2)\). Its first two terms give \(J_{rp}(J_{gp}+J_{rg})\). The third gives
\begin{equation*}
\fitmath{.987\linewidth}{J_{rp}H_g+J_{gp}(H_r+r_Yr_W)+J_{rg}(H_p+p_Yp_W)
                +r_Wp_W(g_Y)^2+r_Yp_Y(g_W)^2 .}
\end{equation*}
The cross products cancel, giving \eqref{eq:calculation-157}. In one variable \eqref{eq:calculation-160} becomes \(a\partial_R\log g\) with \(a=x(Y)Y\,\partial_Y R\). These identities are used as identities of sums of residues with the original polynomial expressions \eqref{eq:calculation-156}, \eqref{eq:calculation-157}. Equivalently do the characteristic-two calculation over a universal ring of coefficients with the indicated monic reductions, invert the generic Jacobian, and then clear only the unit denominators in the original residue expressions. Each finite coefficient identity specializes: monic division or the leading-term expansions give polynomial identities, with no division by the specialized Jacobian. One can insert a scale variable for the weight gains and truncate after this calculation. In particular no separability of the reduced equations is used.

Multiplicativity follows from \eqref{eq:calculation-156}: \(D\) adds modulo precision \(2e\), and \eqref{eq:calculation-157} adds in each argument modulo the precision in the trace. To check independence under \(g\mapsto g+rh,\ g^\dagger\mapsto g^\dagger+r^\dagger h^\dagger\) with matched \(h\) of complementary weight, the terms with \(\mathcal{N}r^\dagger\,\mathcal{N}h^\dagger\) cancel precisely the change of \(D_r\Omega_{{\bf p},r}(g)\) at the equations. The additional cross term in \(D_g\) there is \(2\Pi(r^\dagger h^\dagger/g^\dagger)\), since conjugation is the identity modulo the indicated precision. In \eqref{eq:calculation-159} the logarithmic Jacobian pulls back to its square. Thus at a simple upper zero the cross term gives the trace of the coefficient of \(RS\) in \(a R h/g\), namely \(\partial_S(a h/g)\). This equals exactly the change in \eqref{eq:calculation-160}. The single-variable computation uses the coefficient of \(R\). These equalities cancel as signs. The same proof works for the other equation. Division gives matched quotients for a simultaneous change of representatives with zero remainders, since reduction commutes with matching. If just one representative changes by a relative error of order \(\ge e\), use the ordinary calculation below on the quotient. This also handles independently chosen representatives of equal classes.

For use in elimination, multiplying an equation by a matched analytic unit leaves \eqref{eq:calculation-156} unchanged in the phase: in the first residue the extra terms lack that pole, and in \eqref{eq:calculation-160} the derivative of the scaling factor cancels the derivative of the changed coordinate. Adding a matched multiple of another equation works as well. In \(R\mapsto R+S h\) the extra cross term from the first residue is, by \eqref{eq:calculation-159}, the trace of \(a h(\partial_R\log g)^2\) at the upper zero. Indeed the numerator cross term is \(2\Pi(R S h)\) before dividing by the changed equation, and the numerator of the replacement Jacobian pulls back to its square. From \eqref{eq:calculation-160} the change is just this term: \(\partial_{R'S'}\log g\) gains \(h(\partial_R\log g)^2+h_R\partial_R\log g\), and \(a_{S'}\) gains \(h a_R+a h_R\). The one remaining contribution from \(\partial_{S'}\log g\) cancels \(h a_R\partial_R\log g\). This proves invariance. The calculation uses the local residues, so applies whenever both sets of equations admit the indicated bounded reductions.

\proofstep{2}{The ordinary law of the mixed phase}\hypertarget{proofstep:6301239}{}  Take \(g=1+z,\ g^\dagger=1+z^\dagger\) with increments matched at weight \(l>d/2\). In the first residue only \(2\Pi z^\dagger\) in \(D_g\) is needed, by \(e+l>d\). In the mixed term retain only terms linear in \(z^\dagger\) for the same reason. In the local coordinates above \eqref{eq:calculation-159} gives the coefficient of \(RS\) in \(a z^\dagger\); \eqref{eq:calculation-160} cancels every term except \(z^\dagger\partial_{RS} a\). Here \(\partial_{RS}a=x(Y)\). Indeed \(x(Y)j_0^2\) is annihilated by both derivatives in characteristic two. Write \(a=x(Y)j_0^2YW/j_0\). For any two series \(Y,W\) in \(R,S\), the coefficient of \(RS\) in \(YW(Y_R W_S+Y_S W_R)\) is the square of the constant term of \(Y_R W_S+Y_S W_R\), by multiplication modulo \((R^2,S^2)\). This gives the assertion after multiplying by \(x(Y)j_0^2\). In one variable the same identity follows by differentiating \(Y\) in the equation coordinate. We obtain in the phase
\begin{equation*}
\fitmath{.987\linewidth}{T_{\bf p}(1+z)=\Tr_{L/F}
                   \tr^\dagger(x(Y)z^\dagger).}
\end{equation*}
Here \(\tr,\tr^\dagger\) mean algebra traces over the respective bases. Also
\begin{equation*}
\fitmath{.987\linewidth}{\tr(Xz)\equiv
          N_0\!\left(\tr^\dagger((Y-2x(Y))z^\dagger)\right)
                        \pmod{\pp_F}.}
\end{equation*}
Indeed \(Y-2x(Y)\) matches \(X\) because \(\phi(X)+4X^2\equiv X\) at precision \(e\); multiplication and matrix trace in the bounded bases preserve matching, and \(e+l-d>0\). The upper trace inside that norm has order \(> -e\). The additive window in Lemma~\ref{calcs:F1.6} and \(\psi_L(2b)=\psi_F(\Tr_{L/F}b)\) now give precisely the asserted ordinary law in \eqref{eq:calculation-158}.

Every field element has a matched partner by coefficient transfer in the valuation bases, unique modulo relative order \(e\). For a change in the ground representative alone by \(1+z\) of relative order \(\ge e\), \eqref{eq:calculation-156} contributes exactly \(-\tr(Xz)\) in the phase: \(D_g\) changes by \(-z\) and the other changes have gain \(2e\). This cancels its ordinary label. For an upper change, first take an increment matched at its own weight and use the ordinary calculation, then remove the resulting ground change by the preceding observation. Equivalently first choose the canonical normal-form representatives and then use simultaneous division and this calculation. Multiplication and the same argument in reverse prove bijectivity. For scalars take \(g=N_0g^\dagger\); both terms in \eqref{eq:calculation-156} are zero. This finishes the verification of \eqref{eq:calculation-158}.
\end{proof}

\subsection{The quartic polynomial and the two restrictions}

\begin{lemma}[The full test-label law beyond the irreducible boundary]\label{calcs:F1.10}\label{calc:255uj}
For an induced minimizing mark in \(2L<u<m\), the compact test label is determined on its whole multiplicative group by the inducing perturbation and the two quadratic refinements in the formula below. Its restriction to \(F^\times\) is the inducing perturbation itself. If \(z\) is its normalized inducing midpoint, its full ordinary midpoint is \(\ell(z+z^2/H)\) on orders greater than \(R/2\). These assertions retain both refinements even when their values are nontrivial.
\end{lemma}
\begin{proof}
We return to \(u<m\). The following calculation has no large-height assumption. In contrast to a linear midpoint transfer it keeps two quadratic refinements. For every induced minimizing field it determines the compact testing character on the \emph{whole} multiplicative group from its arithmetic inducing change. It also gives the midpoint throughout \eqref{calc:306l}, beyond the first irreducible boundary.

Write \(T=\Ind_{P/F}\chi,\ \sigma\) for conjugation, with least break \(i\), and set
\begin{equation*}
\fitmath{.987\linewidth}{\begin{gathered}
 L=m-2i,\quad A=m-i=L+i,\quad d=m/2,\quad R=u/2,\quad
 D=(L+R)/2,\quad b=D-L,\quad J=A-D=i-b,\\
                  2L<u<m,\qquad i\le L<2i.
 \end{gathered}}
\end{equation*}
In particular \(R=L+2b<d<2i,\ J>d/2,\ 2J>D,\ J+L/2>A/2\) and
\begin{equation}\label{eq:calculation-161}
\fitmath{.86\linewidth}{J+L/2-D=i-L/2-2b>0 .}
\end{equation}
We use the true raw midpoint \(B\) of \(\chi\), and \(s=B/(B-B^\sigma),\ H=B/s^2\), of \(P\)-orders \(-i,-L\) respectively. Write \(\psi_P\) for the raw trace character, \(\psi_P^\circ=\psi_P(s\,\cdot)\). Let \(E,\gamma\) be the true ordinary compact mark and \(\ell(a+cB)=a+c\gamma\) the affine map. Take any \(\beta\) on \(P^\times\) of height \(\le D\) with coefficient \(z\) at \(\psi_P^\circ\) on grades \(>D/2\), \(v_Pz\ge-D\). Let \(\alpha\) be the compact label change, in the fixed presentation at \(\gamma\), for \(\Ind(\chi\beta)\). It exists and has height \(\le R\) by \eqref{calc:306l}, \eqref{calc:268b} and the common ordinary test classification. Equivalently the two Mackey changes have heights at most \(D,\max(D,L)\) and give distance \(\le 2D-L=R\). We use the positive inducing change throughout.

For \(C\in F\) put \(h=\max(0,-v_F C)\), \(k=|2h-m|\) if \(v_F C<0\); when \(C\) is integral use the zero-shift convention below. Set
\begin{equation*}
\fitmath{.987\linewidth}{p=B+C,\quad M=\max(m,2h)-i,\qquad t=sz/p,\qquad d_C=a_C/p ,}
\end{equation*}
where
\begin{equation}\label{eq:calculation-162}
\fitmath{.86\linewidth}{\psi_P(a_C x)=\psi_F(CN_{P/F}x)\quad (v_Px>M/2),
               \qquad v_P a_C\ge-i-h.}
\end{equation}
The norm expression is additive on this lattice by the cross trace bound; the valuation follows by triviality from \(h+1\) or by taking zero if the law is trivial. For integral \(C\) take \(a_C=0\). Write
\begin{equation*}
\fitmath{.987\linewidth}{q_\chi(x)=\psi_P(Bx)/\chi(1+x),\qquad
 q_{\beta,z}(x)=\psi_P(sz x)/\beta(1+x).}
\end{equation*}
Then
\begin{equation}\label{eq:calculation-163}
\fitmath{.86\linewidth}{{\alpha(\gamma+C)=\beta(B+C)\,
   \frac{\psi_P(sz\,t)\,\psi_F(CNt)}
        {q_{\beta,z}(d_C)\,q_\chi(t)} .}}
\end{equation}
On \(F^\times\) one has \(\alpha=\beta\) by determinants. This is a formula at every field argument, even when \(q_{\beta,z}(d_C)\ne1\). The latter is the obstruction to using just \eqref{calc:301f} with an increased cutoff.

\proofstep{1}{Scalar tests of the transferred character}\hypertarget{proofstep:6307624}{}  For \(C\) of negative order choose a scalar \(\mu\) ordinary there. The high line \(\zeta=\chi\mu_P\) has height \(M\), with raw coefficient \(p'=p+a_C\) on grades \(>M/2\), by the trace and norm of the increment there. In fact \(M\ge A,\ v_Pd_C\ge M-h=(L+k)/2\). The ratio of the two quadratic standards and \eqref{eq:calculation-151} give
\begin{equation*}
\fitmath{.987\linewidth}{\alpha(\gamma+C)
        =\beta(p'+sz)\,\zeta(1+w)\psi_P(-sz),
                       \qquad w=sz/p'=t/(1+d_C).}
\end{equation*}
Here the testing coefficient \(sz\) is ordinary already on grade \(\lceil M/2\rceil\). Both \(w,t\) have order \(\ge M-D=J+(M-A)>D/2\), and the full norm increment of either has ground order \(>h/2\). For the latter use \(J>d/2,\ J+i>d\) and add \(M-A=2(h-d)\) when \(h>d\). Thus
\begin{equation*}
\fitmath{.987\linewidth}{\alpha(\gamma+C)
    =\beta(p')\,\psi_P(sz\,w)\,
          q_\chi(w)^{-1}\psi_F(CNw)\psi_P(-a_Cw).}
\end{equation*}
Put \(v=w-t\), of order \(\ge M-D+(L+k)/2>M/2\). Equation \eqref{eq:calculation-161} allows \(w\) to be replaced by \(t\) in the first phase. In \(q_\chi\) the refinement on \(v\) is one and its cross term is killed by \(2(M-D)+(L+k)/2>M\), again \eqref{eq:calculation-161}. The cross trace of \(C\,t v^\sigma\) is killed by this same inequality, since \(2h-i\le M\). Crucially the remaining change in the norm, \(\psi_F(CNv)\), cancels \(\psi_P(-a_Cv)\) by \eqref{eq:calculation-162}. One cannot discard the norm of this error by a positive-order assertion alone. Finally \(a_C t=sz d_C\), giving \eqref{eq:calculation-163}. At zero take \(\mu=1\); integral \(C\) changes neither field label by its relative order \(\ge m\), and the changes of \(t\) are beyond all the indicated pairings. This proves \eqref{eq:calculation-163}.

\proofstep{2}{Full ordinary midpoint}\hypertarget{proofstep:6309423}{}  An ordinary coefficient for \(\alpha\) is
\(X=\ell(z+z^2/H)\). Indeed, for \(v_P y>R/2\) we have
\begin{equation}\label{eq:calculation-164}
\fitmath{.86\linewidth}{\alpha(1+\ell y)=\psi_P^\circ((z+z^2/H)y).}
\end{equation}
For \(y=aB\) of odd order \(k>R/2\) take \(C=1/a\), so \(M=A+k\). Both refinements in \eqref{eq:calculation-163} are trivial by \(L+k>D,\ J+k>A/2\). The raw \(sz\,t\) has order at least \(-R+k> -i\), so is killed. The norm phase has argument \(a N(sz)/N(1+aB)\). Remove its denominator: the ground error has doubled order at least \(2k-R>0\). Replace \(N(sz)\) by \(\Tr(s(sz)^2)\) by the identity of \eqref{calc:306f} with both conjugation gains \(i\), costing order at least \(k-R+i>0\) after multiplication by \(a\). The result is the quadratic term in \eqref{eq:calculation-164}. For scalar \(y\) this extra term is invisible since \(v_P\Tr(s z^2/H)\ge i-R\) by the difference-of-squares identity of \eqref{calc:301f}, and \(R<2i\). Factor off the scalar for a general \(y\), using \(2v_Py>R\). Finally \eqref{calc:296b} gives relative product precision \(\ge L\) here, since \(2(\lfloor m/4\rfloor+1)>L\); the normalized trace discrepancy on an affine argument of order \(t\) has doubled order \(\ge t+L\), from the trace difference of order \(\ge-i\). This transfers the phase at weights \(>-R/2\), proving the assertion about \(X\).

\proofstep{3}{Shallow variations of the test label}\hypertarget{proofstep:6310891}{}  If \(\beta\) changes by \(\beta_0\) of height \(\le D/2\), one can keep \(z\). The exact quotient of \eqref{eq:calculation-163} at \(\gamma+C\) is then
\begin{equation}\label{eq:calculation-165}
\fitmath{.86\linewidth}{\beta_0(B+C+a_C).}
\end{equation}
In particular this shallow map is independent of the entire original test change. Taking \(\beta=1\) or using the Mackey heights shows that the corresponding change of compact label has height \(\le D/2\). Hence
\begin{equation*}
\fitmath{.987\linewidth}{\mathcal{W}(a+c\gamma)=a+cB+c a_{a/c}\quad(c\ne0),
             \qquad \mathcal{W}(a)=a}
\end{equation*}
defines a multiplicative map modulo \(U_P^{\lfloor D/2\rfloor+1}\), by varying all \(\beta_0\). Indeed it is a filtered isomorphism to that precision. For an increment of odd grade \(k\le D/2<L\), the added term has grade \(\ge(L+k)/2>k\); for even grades factor off the ground component. The same estimates on deeper increments give the cutoff. On successive residues the map is therefore the original affine isometry, and it preserves valuation. The correction to the argument in \eqref{eq:calculation-165} need not vanish for \(D>L\).
\end{proof}

\begin{lemma}[A quartic polynomial for shallow variation]\label{calcs:F1.11}\label{calc:255uk}
In the setup of Lemma~\ref{calc:255uj} with \(2L<u<m\), every compact relative parameter \(\rho\) admits a monic quartic \(F\) over \(P\), with root valuation \(-D\), such that every admitted inducing change satisfies
\begin{equation}\label{eq:calculation-166}
s^4F(z)\equiv\mathcal W\!\left(\gamma^2N_{E[g]/E}(g-\ell\phi(z))\right)
\pmod{U_P^{\lfloor D/2\rfloor+1}}.
\end{equation}
Its coefficient defines an actual odd quartic ordinary type. This determines the ordinary coefficient and shallow variations; the higher label, absolute factors and ground descent require further arguments.
\end{lemma}
\begin{proof}
Keep Lemma~\ref{calc:255uj} with \(b=D-L>0,\ R=L+2b\). Start with any compact relative parameter \(\rho\) of \eqref{calc:269b}, of odd Swan \(u\) over \(E\). Let \(g\) be its ordinary compact coefficient, \(p=\Tr g,\ n=Ng\). Put \(p_0=\ell^{-1}p,\ n_0=\ell^{-1}n\), \(k=\lfloor D/2\rfloor\) and use \(N\) also for \(N_{P/F}\) on \(P\). Define
\begin{equation*}
\fitmath{.987\linewidth}{\phi(Z)=Z+Z^2/H,\qquad
                   f_0(Z)=n_0-p_0\phi(Z)+\phi(Z)^2 .}
\end{equation*}
Write \(X=\ell\phi(z)\) for an admitted inducing change in
Lemma~\ref{calcs:F1.10}, and \(G\) for a root of the quartic
\(F\) in \eqref{eq:calculation-166}. Here \(\mathcal W\) denotes the corrected map \eqref{eq:calculation-165}. The polynomial is monic, and its four weights give a valuation basis over \(P\) since \(4D=2L+u\) is odd. In particular the odd quartic compact class of coefficient \(G\) exists with its full ordinary character. For any of its extending labels the ratio under \(\beta\mapsto\beta\beta_0\), \(h(\beta_0)\le D/2\), of its raw standard at \(\beta^{-1}\) is exactly the corresponding ratio of the genuine compact quartic factors at \((\Ind\chi\beta)^\vee\). No shallow norm or trace compatibility condition on \(\rho\) is needed.

\proofstep{1}{Correction of degree at most three}\hypertarget{proofstep:6314327}{}  Set \(l=-2R\). Split into two ground polynomials
\begin{equation*}
\fitmath{.987\linewidth}{n_0-p_0 U/H+U^2/(NH)=A_0(U)+B A_1(U),\qquad
               A_0 A_1=\sum_{a=0}^3 h_a U^a .}
\end{equation*}
The degree bound follows because the leading quadratic term is ground. Assign \(U\) ground order \(-D\). The bounds on \(p,n\) give
\(v_F h_a\ge l+m/2+aD .\)
For each \(a\) take the adjoint \(d_a\in P\) by
\begin{equation*}
\fitmath{.987\linewidth}{\psi_P(d_a x)=\psi_F(h_a Nx)
     \quad (v_P x\ge\lceil-l-i-k-aD\rceil),\qquad
                      v_P d_a\ge l+L/2+aD .}
\end{equation*}
Indeed the cross term on this lattice has ground order at least \(m/2-i/2-k=A/2-k>0\). The valuation estimate follows by taking the representative of order \(\ge v_F h_a-i\) as in Lemma~\ref{calcs:F1.10}, or zero for the trivial law. Then take
\begin{equation}\label{eq:calculation-167}
\fitmath{.86\linewidth}{F(Z)=H^2\left(f_0(Z)+\sum_{a=0}^3 d_a Z^a\right).}
\end{equation}
The initial weighted polynomial at order \(-D\) has just its constant and fourth-power terms: \(2D-L=R\), \(v_Pp_0\ge-R+1/2\), and every \(d_a\) gives a strict gain. Thus the assertion about \(G\) follows by Newton valuation and the denominator four. In particular \(F(z)\) has order \(-4D\) throughout the integral test range \(v_Pz\ge-D\), including the endpoints.

\proofstep{2}{Testing the cubic correction}\hypertarget{proofstep:6315707}{}  For \(x=\ell^{-1}N(g-X)=a_0+a_1 B\) one has \(v_Px=l\) and
\(x\equiv f_0(z)\) to relative precision \(L>k\), by the multiplicative estimate of Lemma~\ref{calcs:F1.10}. When extracting only the correction in \(\mathcal{W}\), it is enough to know the affine coordinates to relative weight \(b\). More precisely, on \(v_P y\ge-l-i-k\) the extra term of \(\mathcal{W}(\ell x)\) is represented by
\begin{equation}\label{eq:calculation-168}
\fitmath{.86\linewidth}{\psi_F(a_0 a_1 Ny).}
\end{equation}
Indeed insert \(a_1 y\) into \eqref{eq:calculation-162} with \(C=a_0/a_1\); its order is \(\ge A-k>A/2\) and also \(>(2h-i)/2\) when \(h>d\), using \(v_P a_0\ge l\). The ground and integral-ratio cases give the same formula by triviality. This lattice tests exactly through relative grade \(k\). Altering \(a_0,a_1 B\) at P-orders \(\ge l+b\) costs ground order \(\ge L/2+b/2-k=D/2-k>0\) in \eqref{eq:calculation-168}. Therefore replace \(\phi(z)\) by \(Nz/H\) and \(1/H^2\) in the fourth term by \(1/NH\), since the omitted linear term gains \(b\) and conjugation gains \(i>b\). Thus \eqref{eq:calculation-168} is the character at \(\sum h_a N(z^a y)\), precisely the adjoint of \eqref{eq:calculation-167}. We get
\(\mathcal{W}(\ell x)\equiv F(z)/H^2 .\)
As \(\mathcal{W}(\gamma)=B\) and \(B^2=s^4 H^2\), this proves \eqref{eq:calculation-166}. In particular the four coefficients of the extra polynomial come from one quadratic norm, without a choice of a residue square root for each test.

For the variation assertion, \eqref{calc:267a} reads on the change of test the quotient label at \(\gamma^2 N(g-X)\). Indeed the change has height \(\le D/2<R/2\), so \(X\) stays fixed and the lower quadratic standard uses \(g-X\). On the odd quartic side the same statement for scalar variation at \(G-z\) gives \(\beta_0(s^4 F(z))\), including the raw additive scaling. This proves the assertion by \eqref{eq:calculation-166}, \eqref{eq:calculation-165}.

\proofstep{3}{Conjugate polynomial}\hypertarget{proofstep:6317689}{}  The ordinary polynomial in \eqref{eq:calculation-167} has the required semilinear congruence through relative precision \(>D/2\) on its coefficients with weight \(-D\). More explicitly the raw coordinate for \(\chi Z\) with \(Z\) of coefficient \(G\) is \(B+sG\). Conjugating this coordinate replaces \(G\) by \(-H+(s^\sigma/s)G^\sigma\), with \(s^\sigma/s=-1+1/s\). The ratio correction gains \(i>D/2\); likewise conjugation on all normalized coefficients gains \(i\). The substitution \(Z\mapsto-H-Z\) fixes \(\phi\) exactly. In the cubic correction the nonconstant displacement terms gain \(b\) and the odd sign changes gain \(v_P2\ge i\), in addition to \(L/2\). Since \(L/2+b>D/2\), the full congruence follows. This checks the ordinary symmetry only; the higher field label, the absolute factors and descent to the ground Weil group are further issues.
\end{proof}

\begin{lemma}[Split comparison on the punctured trace disc]\label{calcs:F1.12}\label{calc:255ul}
In the setup of Lemma~\ref{calc:255uj}, after the prescribed odd tame scaling, fix the odd valuation of the norm and vary the trace over the punctured split disc. The two resulting factors, including the factor of integral break, satisfy the joint character identity and norm congruence displayed below. Both use the same product polynomial, so the comparison requires no separate choices of signs for its two factors.
\end{lemma}
\begin{proof}
There is a useful way of proving the character law for Lemma~\ref{calc:255uk} without expanding the two refinements separately. Keep the odd valuation of the norm fixed and let only the trace move. The split locus needed for this calculation has factors at \emph{different} heights. In particular one of the two corresponding arithmetic factors has an integral break. Using only odd minimal Gauss formulas for both of them would not justify the specialization.

We apply Lemma~\ref{calc:255uj} over a sufficiently large odd tame tower as in Lemma~\ref{calcs:F5.3}, scaling \(m,i,L,R,D\) by its ramification index \(r\); in this paragraph use these scaled letters. We allow further unramified extensions. Put \(S_1=R+1/2,\ S_2=R-1/2,\ D_j=(S_j+L)/2\). Take \(r\) large enough that \(L<S_2<S_1<m/2\). Keep \(v_E n=-2R\). For every \(p\) of order \(-S_1\) the polynomial
\(Y^2-pY+n\)
splits over \(E\), with roots \(g_1,g_2\) of orders \(-S_1,-S_2\), by simple lifting at the larger height. Choose any two labels \(\alpha_j\) of ordinary coefficients \(g_j\) at \(\psi_E^\circ\) on grades \(>S_j/2\) and use the tests \(T_{\alpha_j}\) at the fixed \(\gamma\). Set
\(Z_j=(T_{\alpha_j})|_{W_P}\chi^{-1}.\)
Each has pure break \(D_j\) over \(P\). Indeed \eqref{calc:268b} for the common compact group gives pair Swan \(m+S_j\) with \(T\), hence \(L+S_j\) after removing the induction different. If the restriction splits, the two inducing lines before division by \(\chi\) are conjugate and \(\chi/\chi^\sigma\) has height \(L<D_j\), forcing the same height on both differences. Here and below the common-group calculation in \eqref{calc:268b} applies with \emph{any} two changes of heights \(<a=(m+1)/2\) of nonzero distance: its integrals depend only on their quotient and the central sign of the second input.

Let \(G_j,\lambda_j\) be the rank-two ordinary coefficient and field action of \(Z_j\) at \(\psi_P^\circ\), including a scalar shift, or the two line coefficients and labels on the split algebra. We use
\begin{equation*}
\fitmath{.987\linewidth}{F_*(W)=\prod_{j=1,2}N(W-G_j),\quad
   x_z=\gamma^2(n-pX+X^2),\quad X=\ell\phi(z).}
\end{equation*}
For all \(\beta,z\) as in Lemma~\ref{calcs:F1.10} with height and coefficient height bounded by an integer \(h<D_2\), using an ordinary coefficient on grades \(>h/2\), we have
\begin{equation}\label{eq:calculation-169}
\fitmath{.86\linewidth}{{\displaystyle
 \prod_j\lambda_j(1-z/G_j)
 =\prod_j\alpha_j(1-X/g_j)\,
       \psi_E^\circ(2X)\psi_P^\circ(-4z)\,
                  \frac{\beta(s^4F_*(z))}{\alpha(x_z)} .}}
\end{equation}
Here \(\alpha\) is the label of the changed inducing test. We use \(h\ge L\); for smaller changes we can use this same upper bound. The midpoint calculation Lemma~\ref{calcs:F1.10} works with \(D=h,\ R=2h-L\) here, by the same strict inequalities in \eqref{eq:calculation-161}, or with any slightly larger bound below \(D_2\). Thus \(\alpha\) has height \(<S_2\), and \(X\) is ordinary on both middle shells.

To prove \eqref{eq:calculation-169}, compare the product of the two true quadratic pairs at \((\Ind\chi\beta)^\vee\) with its value at \(T^\vee\). On \(P\) the induction constants disappear. Formula \eqref{eq:calculation-315}, whose shell proof needs just strict inequality of the twisting height with the full depth and ordinariness on the middle shell, gives
\begin{equation*}
\fitmath{.987\linewidth}{\psi_P^\circ(-4z)\beta(s^4F_*(z))
                           \prod_j\lambda_j(1-z/G_j)^{-1}.}
\end{equation*}
This works at the integral \(D_j\) with its whole middle sum, even for a scalar-leading input. On \(F\) the two central signs of \eqref{calc:268b} multiply to one. The two line variations on \(E\) by the same shell calculation give
\(  \psi_E^\circ(-2X)\alpha(x_z)\prod_j\alpha_j(1-X/g_j)^{-1}.\)
This proves \eqref{eq:calculation-169} by the already established local rank-two result alone.

In particular for \(h_0<D_2\) integral with \(h_0\ge L\), at all \(v_P z\ge-h_0\),
\begin{equation}\label{eq:calculation-170}
\fitmath{.86\linewidth}{s^4F_*(z)\equiv\mathcal{W}(x_z)
                         \pmod {U_P^{\lfloor h_0/2\rfloor+1}} .}
\end{equation}
Vary \(\beta\) at fixed \(z\) through the characters of heights \(\le h_0/2\) and use \eqref{eq:calculation-165}. Both \eqref{eq:calculation-169} and \eqref{eq:calculation-170} use the product polynomial, so they require no choices of matching signs for two separate coefficient substitutions.
\end{proof}

\subsection{The principal character and comparison of individual factors}

\begin{proposition}[The joint character law below the scalar Swan]\label{calcs:F1.13}\label{calc:255um}
In Lemma~\ref{calc:255uk}, the quartic polynomial may be chosen so that one character \(\lambda\) on \(U_{P[G]}^1\), ordinary at \(G\) above order \(D/2\), realizes all the inducing-label variations of Lemma~\ref{calc:255uj} simultaneously by the displayed prescription. It satisfies every relation among these variations, including nonordinary ones. Thus the entire normalized response at the original inducing field through height \(D\) is realized by one actual odd quartic, without a conductor bound.
\end{proposition}
\begin{proof}
In Lemma~\ref{calc:255uk} put \(K=P[G]\), \(\Lambda\) the field label at \(g\) of \(\rho\), at the indicated normalized character. One can choose the polynomial there so that the following prescription holds for one character \(\lambda\) on \(U_K^1\), ordinary at \(G\) on orders \(>D/2\) in \(P\)-units:
\begin{equation}\label{eq:calculation-171}
\fitmath{.86\linewidth}{{\displaystyle
  \lambda(1-z/G)=\Lambda(1-X/g)
     \,\psi_E^\circ(2X)\psi_P^\circ(-4z)\,
       \frac{\beta(s^4F(z))}
            {\alpha\big(\gamma^2(n-pX+X^2)\big)},\qquad
           X=\ell\phi(z).}}
\end{equation}
This holds for every \(\beta,z\) of Lemma~\ref{calc:255uj}. Thus it includes the nonordinary variations and all relations between them. In particular the entire quotient at the original inducing field, for tests through \(D\), is realized on an actual odd quartic. We prove this directly, with no conductor bound. Absolute normalization and the conjugation condition on the whole type are separate.

\proofstep{1}{Choosing adjoints compatible with scaling}\hypertarget{proofstep:6325317}{}  Choose the adjoints in Lemma~\ref{calcs:F1.11} using the slightly enlarged lattice
\(v_P x\ge-l-i-D/2-aD\), with the usual integral rounding. The cross bound there is still \((A-D)/2>0\). This choice continues to work on scaling all heights by any odd tame ramification degree and taking trace characters. Indeed the trace of an increment in that lattice is in the original lattice. In comparing the norm of its trace with the trace of its norm, each cross term is a quadratic cross trace of the same bound, over a tame normal closure. The quadratic break there is the scaled \(i\). This proves the assertion, also under unramified extension. For the embedded \(B,\gamma\) and the norm lifts of the
mark and the changed test labels we use only the quadratic
calculation in Lemma~\ref{calcs:F5.3}, before its treatment
of the recursive character. For this use we take odd Galois
towers. The raw midpoint \(B\) also lifts directly by linearizing the tame norm above the scaled half-height. Consequently on embedded arguments the factors in \eqref{eq:calculation-171} raise to the extension degree. For \(\beta\) use the bound \(\lfloor D\rfloor\) before scaling, so the embedded \(z\) stays ordinary above half that scaled bound. We can use odd tame towers of arbitrarily large ramification with arbitrarily large odd residue degrees, for example powers of 7 for ramification, since 2 has odd order modulo those powers.

\proofstep{2}{Testing relations among the low factors}\hypertarget{proofstep:6326713}{}  Take any finite signed product, with signs \(e_z\) allowing repetitions, and put
\begin{equation*}
\fitmath{.987\linewidth}{H_1(V)=\prod_z(1-zV)^{e_z},\qquad
        H_2(U)=\prod_z(1-XU)^{e_z}.}
\end{equation*}
Suppose \(H_1(1/G)-1\) has order \(>D/2\). We claim the corresponding product on the right of \eqref{eq:calculation-171} equals
\(\psi_P^\circ(\tr_K G(H_1(1/G)-1))\).
This includes all relations with the ordinary group. We use Lemma~\ref{calc:255ul} after scaling, and until descending again all height letters are scaled. An expression said to have an increasing margin has an excess tending to infinity with the tame ramification degree. The input heights are strictly below \(D\) with increasing margin. Choose an integral \(h\) larger than all of them and than \(L\), still below \(D\) with increasing margin. The increments of the relation, in the valuation basis \(1,V,V^2,V^3,\ V=1/G\), have order \(>D/2\) with increasing margin.

Vary \(p=p_{\rm orig}+[t]\pi_E^{-S_1}\), \(t\) a residue variable, leaving \(n\) fixed. The following construction uses only polynomial digits after perfection, also at \(t=0\). To arbitrary fixed finite precision make a monic \(F_t\) equal to \(F\) at zero, approximating \(F_*\) for all \(t\ne0\) to relative weight \(\ge D/2-10\) at weight \(-D\). It also approximates
\(H^2(n_0-p_0\phi+\phi^2)\)
to relative weight \(\ge L/2-10\) everywhere, with \(p_0=\ell^{-1}p\) varying. Here weight means the coefficient bounds separately, with leading fourth-power weight \(-4D\).

\proofstep{3}{One norm adjoint for the family}\hypertarget{proofstep:6328302}{}  One can use \eqref{eq:calculation-167} itself with variable \(p\), including at zero. Only the final comparison with the split product needs coefficient recovery from four values. In the following estimates use \(l=-2R\) and retain weight \(-D\) on the test and \(-D\) in ground units on its norm. Take \(h_0=\lfloor D\rfloor-1\), so \(h_0<D_2\) and \(D-h_0>1\). Throughout this argument \(b=D-L\) grows under dilation.

Indeed \(\ell^{-1}p\) now has order at least \(-R-1/2\). In the split into two ground polynomials in Lemma~\ref{calcs:F1.11}, each affine part, including its basis element, therefore has weight at least \(l-1/2\) in \(P\). Consequently
\begin{equation*}
\fitmath{.987\linewidth}{v_F h_a(t)\ge l+m/2+aD-1,\qquad
 v_P d_a(t)\ge l+L/2+aD-1 .}
\end{equation*}
The fourth-degree coefficient of the product of affine parts is still zero. We use the very same enlarged adjoint lattice as at zero: the lower bound on the order of the quadratic cross trace is now \((A-D)/2-1>0\) for the chosen large dilation. Take the original \(d_a(0)\) plus the adjoint for \(h_a(t)-h_a(0)\), the latter zero at zero. The valuation bound follows by testing where the norm character is trivial, or choosing zero if it is already trivial on the entire lattice. This construction is polynomial in perfected residue digits at every fixed precision. In detail use a basis of the adjoint test lattice over the integers of the maximal unramified subfield. On a basis vector times a Teichm\"uller coefficient the norm multiplies by its square. Move that square by inverse Frobenius under the absolute unramified trace, then take the linear trace dual in the fixed basis. Additivity on the lattice proves the identity on all sums of such multiples. For the valuation bound one can take the basis given by the successive powers of a uniformizer starting at the lattice cutoff: each deeper ideal cuts these basis lines separately in powers of 2. Truncate the dual coefficients modulo the annihilator, with zero representative for a trivial phase. These operations involve no division by a varying digit.

With these adjoints use exactly \(F_t\) of \eqref{eq:calculation-167}. At any \(v_Pz\ge-h_0\) both the varying norm and its affine lift have order \(l\) with the leading digit of \(n\): the term \(pX\) gains at least \(2(D-h_0)-1/2>0\). For these values put \(h=-v_Pz\le h_0\), with \(z=0\) handled directly, and \(\epsilon=D-h\ge D-h_0>1\). Both affine arguments have P-order \(l\), so their two affine components separately have that lower bound. Replacing \(\phi(z)\) by \(Nz/H\), and \(H^2\) by \(NH\) in the fourth term, changes the argument to relative P-order at least \(b+\epsilon-1/2\). The possible leading term is \(-p_0z\); the square term gains \(2b+2\epsilon\), and the terms containing conjugation or 2 are deeper since \(i>b\). Hence on the lattice testing through \(h_0/2\) the change in \eqref{eq:calculation-168} has ground order at least
\(L/2+(b+\epsilon-1/2)/2-h_0/2\ge D-h_0-1/4>0\).
This retains the positive margin at the four auxiliary probes without doubling the gain of a P-coordinate error when passing to ground order. Multiplicative transfer loses at most a half unit from its precision \(L\), still exceeding \(D/2\) after dilation. The proof of \eqref{eq:calculation-166} now gives
\begin{equation}\label{eq:calculation-172}
\fitmath{.86\linewidth}{s^4F_t(z)/\mathcal{W}(x_z)\in U_P^{>h_0/2}.}
\end{equation}
This includes the four additional pairs used below. Here \(\mathcal{W}\) is needed only at the indicated precision. At \(x_z=c(\gamma+C)\) the order is fixed odd with fixed leading digit, so \(c\) has fixed leading digit, \(h(C)<m/2\) and \(M=A\). The same fixed-basis calculation gives a regular representative of \(a_C\) in \eqref{eq:calculation-162}. Its ambiguity has relative order at least \(A-\lfloor A/2\rfloor>D/2\).

The bound on \(d_a(t)\) proves the second polynomial approximation directly with loss one. For \(t\ne0\), compare \eqref{eq:calculation-172} with \eqref{eq:calculation-170} at four points of order \(-h_0\) with distinct leading residues. We can enlarge the residue field by odd degree first, so
these four nonzero directions are available even over the
smallest original field. Write \(F_*-F_t=\sum_{a=0}^3 b_a W^a\).
The two values have order \(-4D\) at every probe. The
Vandermonde matrix in the four units is integral with unit
determinant, hence
\[
 v_P(b_a)+ (4-a)D > h_0/2-a(D-h_0)
 \ \ge\ D/2-\tfrac72(D-h_0)>D/2-10 .
\]
Here \(D-h_0\) is \(5/4\) or \(7/4\). This estimate is
coefficientwise and independent of both split labels. The construction avoids choosing any varying split root at the target.

\proofstep{4}{Preserving the polynomial remainder}\hypertarget{proofstep:6332819}{}  Write \(M_t(V)=V^4 F_t(1/V)/F_t(0)\), monic. Its coefficients have the bounds for roots of order \(\ge D_2\), by the two approximations or directly by Lemma~\ref{calcs:F1.12}. Fix the four coefficients of the remainder of \((H_1-1)/V\) modulo \(M_0\) and require that same remainder modulo \(M_t\). This can always be done by adjoining four factors
\begin{equation*}
\fitmath{.987\linewidth}{\prod_{j=1}^4\frac{1-(a_j+c_j)V}{1-a_j V}}
\end{equation*}
to \(H_1\), with \(a_j\) of height \(h\) and distinct leading residues, \(v_P c_j>-h\), \(c_j=0\) at \(t=0\). Here are the division and precision details. Use the weight
\(\nu_d(\sum x_a V^a)=\min_a(v_Px_a+ad)\) in \(V\).
Write \(R_0(V)\) for the degree \(<4\) remainder of
\((H_1-1)/V\) at \(M_0\). Since the four powers \(V,\ldots,V^4\)
at \(1/G\) have distinct valuations modulo one,
\(\nu_D(VR_0)>D/2\) with increasing margin. This also holds
at \(D_2=D-1/4\), losing at most one.

Set \(V=\pi_P^h T,\ N_t(T)=\pi_P^{-4h}M_t(\pi_P^hT)\).
This monic reduces to \(T^4\). All denominators are units
in the order modulo \(N_t\), since they have constant term
one modulo \(\pi_P\) in the truncated polynomial ring.
For \(u_j=\pi_P^h a_j,\ y_j=\pi_P^h c_j\), solve in that order
\[
 \frac{1}{T}\left(
 H_1(\pi_P^h T)\prod_{j=1}^4
 \frac{1-(u_j+y_j)T}{1-u_jT}-1\right)
       =\pi_P^h R_0(\pi_P^hT).
\]
On the left cancel \(T\) before reduction. The target reduces
to zero since it was obtained by this same division at
\(t=0,\ y=0\) with all original factors congruent to one.
At zero the derivative columns modulo \(\pi_P\) are
\(-(1,\bar u_j,\bar u_j^2,\bar u_j^3)^{\mathsf t}\).
Their fixed invertible matrix gives unique successive digits
\(y_j\in\pp_P\), polynomial in the perfected digits of \(t\).
At \(t=0\) they are zero. Include the four pairs in both
lists, choosing test characters ordinary at their prescribed
coefficients on grades \(>h/2\), identical within a cancelling
pair at zero. We continue to write \(H_1,H_2\) for the
corrected lists. Now \(H_1-1\equiv VR_0\bmod M_t\).

For the reciprocal monics at \(F_*\) on the punctured disc,
and at \(H^2(n_0-p_0\phi+\phi^2)\) everywhere, the relative
coefficient gains over \(M_t\) at weight \(D_2\) are at least
\(D/2-12\) and \(L/2-12\), respectively. Indeed all constant
terms before reversal have the same order \(-4D\) and
leading digit. Reversal and division by that constant use
the bounds of Step~3, with at most two grades allowed for
the shift of weights. All the monic reductions preserve
\(\nu_{D_2}\). For the last monic this follows also by giving
\(\phi\) weight \(-S_2\) at \(W\) of weight \(-D_2\).
If two reductions differ by relative weight \(c\) in their
monics, their remainders on \(V^a\) differ at weight at least
\(aD_2+c\), by successive reduction of the highest power.
The expansion of \(H_1-1\) has coefficient of order at least
\(-ah\) at every \(V^a,\ a\ge1\), and zero constant.
It converges at this weight since \(h<D_2\). Thus replacing
the monic costs an error of weight at least \(c+D_2-h\).
Consequently \(H_1-1\) still has weight \(>D/2\) with
increasing margin on the split side, and \(>L/2\) with
increasing margin in the last algebra.

In the last algebra use \(U=1/\phi(W),\ V=1/W\). The equations are
\(V^2-UV-U/H=0,\qquad U^2-(p_0/n_0)U+1/n_0=0 .\)
These replacements preserve weights \(D_2,S_2\). The norm of \(1-zV\) along the first equation is exactly \(1-\phi(z)U\). For an increment \(a+cV\) of weight \(w\),
with \(a,c\) reduced in \(U\), its trace and norm are
\(2a+cU\) and \(a^2+acU-c^2U/H\).
These have weights at least \(w+S_2-D_2\) and \(2w\),
since \(v_P2\ge i>S_2-D_2=b-1/4\) and \(S_2+L=2D_2\).
For \(w>L/2\) with increasing margin both bounds exceed
\(R/2=L/2+b\) with increasing margin. This proves the
required bound for the norm of one plus the increment. Affine transfer to \(E\) costs an error of weight at least \(L>R/2\) with increasing margin: use the displayed second equation in monic division and transfer every product with that precision. Thus \(H_2-1\) is ordinary both on the split roots and at the target, with the actual \(X\)'s. Its product of label values is exactly the phase at \(\tr g(H_2(1/g)-1)\) for the varying quadratic algebra, including \(t=0\).

\proofstep{5}{The displacement of the first trace}\hypertarget{proofstep:6335534}{}  Put \(f(W)=H_1(1/W)\), \(\Delta=(F_*-F_t)/F_t\). For \(t\ne0\), modulo positive order,
\begin{equation}\label{eq:calculation-173}
\fitmath{.86\linewidth}{\begin{aligned}
 \tr_{F_*} W(f-1)-\tr_{F_t} W(f-1)
   &=-\Res_{F_t}\Delta\,W\,d\log f\\
   &=\sum_z e_z z\,\Delta(z).                                     
 \end{aligned}}
\end{equation}
Here \(\tr_{F_t}\) means algebra trace. For a rational
differential let its annular residue be the sum of its residues
in \(D-1<-v_PW<D+1\). Equivalently take the coefficient of
\(dW/W\) on the outer boundary minus that on the inner boundary,
as follows by partial fractions. Both root sets lie inside,
since the leading and constant terms respectively dominate
on the outer and inner boundaries by Step~3. The zeros and
poles of \(f\) are outside. Thus the trace difference is the
annular residue of
\(W(f-1)d\log(1+\Delta)\), also for repeated roots by the
multiplicities in the logarithmic derivative.

Measure differential weights on each boundary in \(dW/W\).
Differentiation in that convention loses no order.
Here \(\Delta\) has weight at least \(D/2-20\), and \(f-1\)
has weight at least \(D-1-h\). The error in replacing
\(d\log(1+\Delta)\) by \(d\Delta\) after multiplication
therefore has weight at least
\[
 -(D+1)+(D-1-h)+2(D/2-20)=D-h-42>0
\]
after dilation. Integrating by parts gives
\[
 -\Delta W\,d\log f-\Delta(f-1)(dW+W\,d\log f).
\]
In the second term replace \(f-1\) by \(VR_0(V)\).
The difference cancels the denominator \(F_t\) of \(\Delta\)
at every root with its multiplicity, so has zero annular
residue. The replacement has weight \(>D/2\) with increasing
margin on both boundaries, losing at most four from its
weight at \(D\). Thus this second term has residue of positive
order. Finally \(W\,d\log f=\sum_z e_z z\,dW/(W-z)\).
The product with \(\Delta\) has no residue at infinity,
since \(\deg(F_*-F_t)<4\). Taking the complementary residues
at the \(z\)'s gives the positive sign in
\eqref{eq:calculation-173}. Its right side is exactly the change of the \(\beta\)-product from \(F_t\) to \(F_*\) by ordinariness. Hence \eqref{eq:calculation-169} proves the desired relation with \(F_t\) at every \(t\ne0\).

\proofstep{6}{Regular specialization of the character quotient}\hypertarget{proofstep:6337053}{}  The two ordinary traces are polynomial in perfected digits to arbitrary required precision. For the remaining quotient use \eqref{eq:calculation-163} with \(x_z=c(\gamma+C),\ w=sz/(B+C)\). By \eqref{eq:calculation-172} it is exactly
\begin{equation*}
\fitmath{.987\linewidth}{\psi_P^\circ\!\left(z\left(\frac{s^4F_t(z)}{c(B+C+a_C)}-1\right)\right)
       q_\chi(w)\,\psi_P(sz(d_C-w))\,\psi_F(-CNw).}
\end{equation*}
No choice of extensions of the varying \(\beta\)'s
or \(\alpha\)'s enters this expression. Indeed
\(v_E x_z=-2m-u\) is odd with fixed leading digit,
so \(v_Fc=-(m+u)/2\) with fixed leading digit and
\(v_F C>-m/2\). Thus \(v_Pw\ge A-h>0\), and the
adjoint of \eqref{eq:calculation-162} can be taken on
the single lattice of orders \(>A/2\) even when \(C\)
becomes integral or zero. In particular \(v_P d_C>0\).
All inversions use fixed leading digits, also at zero and
for the four cancelling pairs. The denominator in the
first phase is precisely \(\mathcal W(x_z)\) to the
precision of \eqref{eq:calculation-172}. Since \(h<h_0\)
after dilation, only the ordinary law of \(\beta\) is used. In the further unramified extensions \(\chi\) is norm lifted. Its principal-unit evaluation is the additive trace of a finite polynomial in Teichm\"uller powers by the formal logarithm argument of Lemma~\ref{calc:255tj}. The same holds for the discrepancy of the relation. Such a phase trivial at all nonzero \(t\) is trivial at zero: sum the additive exponents over all nonzero Teichm\"uller lifts in a sufficiently large odd unramified degree, clearing the bounded inverse Frobenius powers. Only the constant survives and both the number of units and the extension degree are odd. This proves the relation at zero. Descend the original tame extension by the odd power rule, since all these unit phases have 2-power order. This proves the claim, and extending the prescribed character from the generated subgroup to the finite principal-unit quotient gives \eqref{eq:calculation-171}.

In particular no inference of multiplicativity from the sign of a quadratic refinement is required. The two refinements survive together in the regular quotient, and the entire displacement of a true ordinary polynomial cancels in \eqref{eq:calculation-173}.
\end{proof}

\begin{proposition}[The canonical principal character and Weil descent]\label{calcs:F1.14}\label{calc:255un}
We continue with Proposition~\ref{calc:255um}, including its strengthened adjoints. Put \(\eta=\chi/\chi^\sigma,\ \omega=\omega_\rho\). There is a unique principal character satisfying \eqref{eq:calculation-171} also after all the odd tame lifts used there. It satisfies
\begin{equation}\label{eq:calculation-174}
\fitmath{.86\linewidth}{\lambda(q)=\eta(q)^{-2}\omega(N_{P/F}q)
                                      \qquad(q\in U_P^1).}
\end{equation}
Choose this same prescription on residue units. Normalize an extension to \(K^\times\) by
\begin{equation}\label{eq:calculation-175}
\fitmath{.86\linewidth}{w_P(Z)=\omega(\gamma)^{-1}
                                  w_E(\rho,\psi_E^\circ),}
\end{equation}
where \(Z\) is the correspondent under Proposition~\ref{calcs:D6.1} of the resulting odd quartic and \(w_P\) uses the raw trace. Such extensions exist. Then
\begin{equation}\label{eq:calculation-176}
\fitmath{.86\linewidth}{Z^\sigma=Z\eta,\qquad
  w_F\big(Y\otimes(\Ind\chi\beta)^\vee\big)
      =w_F\big(\Pi\times(\Ind\chi\beta)^\vee\big)
                                \quad (h(\beta)\le D) .}
\end{equation}
Here the compact test notation means its true local quadratic class. Both extensions \(Y\) of \eqref{calc:253c} work. This is an absolute marked comparison on the original inducing field. It does not choose the other ground sign or assert the determinant on a uniformizer.
\end{proposition}
\begin{proof}
\proofstep{1}{Generating principal units by low factors}\hypertarget{proofstep:6340376}{}  We give the calculation also in degree two.
Temporarily write \(d=4\) or \(2\) for the degree, \(N\) for
the odd Swan, and \(r\) for the odd ramification index in
a tame tower. In the present application \(N=4D\) before
scaling. Use a uniformizer \(\pi\) of the enlarged base and put
\[
 h=\lfloor rN/d\rfloor,\qquad T=\pi^{-h}/G,\qquad c=rN-dh .
\]
The grade of \(T\) upstairs is \(c\), prime to \(d\), with
\(0<c<d\). Its monic therefore reduces to \(X^d\), and
\(1,T,\ldots,T^{d-1}\) have distinct grades modulo \(d\).
Let \(\mathcal A=\OO[T]\) over the enlarged base order.
If \(1+y\) is an embedded principal unit, the grade of
\(y/T\) is at least \(r-c\). For \(r>dc\) this exceeds
\((d-1)c\), so every coefficient of \(y/T\) in that basis
is divisible by \(\pi\).

Choose \(d\) units \(u_i\) with distinct residues, increasing
the residue field by odd degree if necessary. The map
\[
 (x_i)_{i=1}^d\longmapsto
 T^{-1}\left(\prod_{i=1}^d\frac{1-(u_i+x_i)T}{1-u_iT}-1\right)
\]
is integral in \(\mathcal A\), since the numerator of the
difference is divisible by \(T\) before reduction. At zero
the derivative columns are \(-(1-u_iT)^{-1}\).
Modulo \(\pi\) their coordinates are
\(-(1,u_i,\ldots,u_i^{d-1})^{\mathsf t}\).
Hensel's lemma therefore realizes \(y/T\) with all
\(x_i\in\pi\OO\). Thus \(1+y\) is exactly a quotient of
products of \(d\) low factors \(1-z/G\) on each side,
all with \(v(z)=-h\).

We use \eqref{eq:calculation-171} in this extension and take the unique root of its degree on the 2-primary values. This is independent of the product and extension by the relation theorem and the power rule in a common larger tower. The construction gives characters in the tower, invariant under the Galois group over the initial data, with the power rule on embedded arguments. They are therefore the norm lifts on principal units: multiply the values on all conjugates and use oddness. This proves existence, ordinariness and uniqueness. The same proof suffices on any cofinal sequence of the towers used in Proposition~\ref{calcs:F1.13}.

For \eqref{eq:calculation-174} we may assume \(q\ne1\).
First generate \(q^{-1}=H_1(1/G)\) over one odd tame tower
as above. These generators can have height \(D_2\) in the
letters of that tower. Keep the resulting finite list fixed
and apply the relation calculation of
Proposition~\ref{calc:255um} after a \emph{further} odd tame
dilation. Each fixed height now lies below \(D_2\) by an
increasing margin. With the newly scaled letters choose the
auxiliary height \(h\) above these heights and \(L\), with
\(D-h\) tending to infinity and \(10(D-h)<v_P(q-1)\).
This is possible since the original height gaps and
\(v_P(q-1)\) all scale linearly.

The target remainder of \(qH_1-1\) is zero. To adjust the
four pairs in Step~4 use the same left side after division
by \(T\), with right side
\[
 (q^{-1}-1)T^{-1}\pmod {N_t(T)},\qquad
 T^{-1}=-\frac{N_t(T)-N_t(0)}{T N_t(0)}\pmod {N_t(T)} .
\]
Indeed \(v_P N_t(0)=4(D-h)\), with fixed leading digit.
The right side has positive order, is regular in the
parameters, and at \(t=0\) is attained with all corrections
zero. The same invertible derivative gives the four pairs.
For the subsequent monic replacements the constant \(q-1\)
has no reduction error, and the other terms have the same
extra gain \(D_2-h\) as before.

The norm along the equation for \(V\) now gives the extra
factor \(q^2\). Replace it by \(N_{P/F}q\) for the transfer
to \(E\). Their quotient differs from one at order at least
\(i+v_P(q-1)>R/2\), so the new argument is still ordinary.
This bound is used only for membership. The actual evaluation
uses \(N_{P/F}q\), including inside the trace. The split formula on the first side takes precisely the extra factor
\begin{equation*}
\fitmath{.987\linewidth}{\prod_j\det Z_j(q)=\eta(q)^{-2}(\alpha_1\alpha_2)(N_{P/F}q),}
\end{equation*}
by the two quadratic determinants. The last term combines with \(H_2\) in the ordinary
trace. For \(f=qH_1(1/W)\) the logarithmic derivative in
\eqref{eq:calculation-173} is unchanged and \(f-1\) still
has weight at least \(D-1-h\) on the annular boundaries.
Its reciprocal remainder at the moving monic is zero.
At the special point the first trace therefore vanishes.
The second trace gives the original label at
\(N_{P/F}q\) times the product of its low evaluations.
Consequently the specialized identity is
\[
 1=\eta(q)^{-2}\omega(N_{P/F}q)\,
                 \lambda(H_1(1/G)).
\]
The embedded quantities descend by the odd power rule on
principal values, proving \eqref{eq:calculation-174}. This argument proves the restriction even for a unit of the first grade, for which just using \(q^2\) without transferring the argument would not give an exact determinant calculation.

\proofstep{2}{Unramified normalization and conjugate invariance}\hypertarget{proofstep:6343409}{}  The twist by an unramified character on \(P\) changes the raw root by its value to a power of absolute exponent \(4D+4i\), odd, by the raw conductor or valuation of \(sG\). Thus \eqref{eq:calculation-175} is possible. For the odd standard quotient at \(\beta^{-1}\) use the ordinary shell at \(G-z\), giving
\(\psi_P^\circ(-4z)\lambda(1-z/G)^{-1}\beta(s^4 F(z)).\)
The same shell at \(g-X\) gives \eqref{calc:267a} divided by its value at the mark. This proves equality of the roots over \(P\) with the desired compact answers, before extending. For \(Z'=Z^\sigma/\eta\) the quotient is the same: its raw value at \(\beta^{-1}\) is the value for \(Z\) at the inverse of \(\beta^\sigma/\eta\), and these give conjugate inducing characters. This applies also to the normalized quotients in every tame tower: use the constructed odd compact class there with the lifted principal label, with any uniformizer normalization. No identification of its arithmetic parameter by tame restriction is needed.

Here are details that turn this equality into conjugacy of types. The class of \(Z'\) is the conjugate odd class twisted by the line, by uniqueness in Proposition~\ref{calcs:D6.1}. Its ordinary coefficient at \(\psi_P^\circ\) is \((s^\sigma/s)G^\sigma-H\): \eqref{calc:296a}'s ordinary calculation for \(\eta\) applies, and the higher determinant terms on the ordinary group are killed since \(D>L\). By the last paragraph of Lemma~\ref{calc:255uk} its polynomial agrees with \(F\) to relative weight \(>D/2\). Align the two multiplication matrices in their power bases. Their difference then has matrix order \(>-D/2\) in base units by the companion column, and the full chains agree. Every element represented in the two bases by the same polynomial has quotient in matrix order \(>D/2\) from 1, by the valuation basis. Thus the two field-times-ordinary groups agree, and the transported action on an element \(x\) of the first field is the original action on the corresponding \(x'\) times
\(\psi_P^\circ(\tr(G'(x(x')^{-1}-1)))\).
On the ordinary group the two laws agree by the strict bound. The twist on the conjugate field uses the determinant.

We record explicitly why ordinary alignment commutes with
the full norm label. The argument applies also in degree two,
with \(D\) the corresponding depth. Let \(P_1/P\) be one
of the Galois extensions used here, of odd ramification index,
including the unramified quadratic extension. Measure orders
in \(P\)-units. The power bases remain valuation bases after
scalar extension, since the ramification index is prime to the
degree of the ordinary field. The coefficient differences
still have relative order \(>D/2\), and both fields translate
the same lattice chain. Write \(x=(1+R)x'\) for corresponding
multipliers over \(P_1\), so \(R\) has order \(>D/2\),
regardless of the valuation of \(x\).
Write \(N x,N x'\) for their respective norms to the
original fields. In the product over the base Galois group,
in any fixed order, write \(\mathfrak P_{>D}\) for the
matrices of order \(>D\). We have
\[
 N x(N x')^{-1}-1
     =\sum_{\sigma} X_\sigma\,\sigma(R)X_\sigma^{-1}
          \pmod{\mathfrak P_{>D}},
 \qquad X_\sigma=\prod_{\tau<\sigma}\tau(x').
\]
Indeed conjugation by a chain translation preserves orders,
and terms with two errors have order \(>D\). Each
\(X_\sigma\) commutes with \(G'\). Pairing with \(G'\)
therefore gives
\[
 \tr\bigl(G'(N x(N x')^{-1}-1)\bigr)
   \equiv \Tr_{P_1/P}\tr(G'R)\pmod{\pp_P}.
\]
Thus the transported label at \(N x\), evaluated using
\(N x'\) and this ordinary correction, is exactly the
transport of the norm label at \(x\). A common unramified
valuation sign is preserved as well, since \(x,x'\) have the
same valuation. This proof does not divide by the residue
degree.

Reading the standard quotient now at the \emph{same} \(G\) shows equality of the two principal labels on every low linear factor, hence on the entire group by generation. Their residue actions agree because conjugation fixes the residues and \(\eta\) is trivial there. They differ at most by an unramified twist \(\theta\) on \(P\) since the odd field is totally ramified.

Applying \(Z\mapsto Z^\sigma/\eta\) twice gives \(\theta^2=1\) by the trivial unramified stabilizer. Equality of the original marked roots gives \(\theta^{4D+4i}=1\). Hence the twist is trivial. This proves the actual invariance and \eqref{eq:calculation-176} follows by \eqref{calc:253c}, \eqref{calc:253d}, with all the conductor powers as well.
\end{proof}

\begin{proposition}[Individual and paired comparisons after restriction]\label{calcs:F1.15}\label{calc:255uo}
In Proposition~\ref{calc:255un}, let \(\nu=(\det Y/\omega_\Pi)\circ N_{P/F}\). This character is unramified. Every individual test induced from \(P\), and every paired test formed with its \(\kappa_{P/F}\)-partner, satisfies the common comparison law below: the discrepancy is one below the relative depth and is the indicated value of \(\nu\) above it. The same law applies to the scalar pairs.
\end{proposition}
\begin{proof}
In the whole setting of Proposition~\ref{calc:255un}, put
\begin{equation*}
\fitmath{.987\linewidth}{\delta_Y=\det Y/\omega_\Pi,\qquad
 \nu=\delta_Y\circ N_{P/F}
             =\det Z\cdot\eta^2/(\omega|_{F^\times}\circ N_{P/F}).}
\end{equation*}
Then \(\nu\) is unramified, by \eqref{eq:calculation-174} and \eqref{calc:258a}. We use dual tests and write \(J_Y(Q),J_\Pi(Q)\) for the signed roots. For an isobaric test use the product. Let \(\kappa\) be the character of \(P/F\). We have the following comparisons.

\noindent\(\bullet\)\enspace For every line \(\xi\) on \(P\), take the one test \(Q=\Ind_{P/F}\xi\), possibly split. Put \(S=\xi/\chi,\ c=1\).

\noindent\(\bullet\)\enspace For every irreducible quadratic \(Q\) not induced from \(P\), take the list \(Q,Q\kappa\). Put \(S=Q|_{W_P}/\chi,\ c=2\).

Then \(S\) has pure depth \(h\ne D\), with zero allowed. The two tests in the second list have the same status, since \(T\kappa=T\). In both rules
\begin{equation}\label{eq:calculation-177}
\fitmath{.86\linewidth}{{\displaystyle
    \prod_{\rm list}J_Y\,/\,\prod_{\rm list}J_\Pi
       =\begin{cases}1& h<D,\\
           \nu(\pi_P)^{c(i+h)}&h>D .
        \end{cases}}}
\end{equation}
In particular the products at every other minimizing field are exact. For scalars the first rule includes the pair \(\mu,\kappa\mu\), using \(\xi=\mu_P\). The unramified factor in the high comparisons is displayed, not assumed trivial. Notice \(D\) has denominator four. For same-Swan quadratic inputs the distance \(d'\) defined by \(\Sw(T\otimes Q^\vee)=m+d'\) at a nonminimizing test equals \(2h-L\), by induction, since both \(P\)-heights are then \(h>L\). The lower cases give precisely the minimizing tests by \eqref{calc:248a}, \eqref{calc:249a}, \eqref{calc:253c}. Indeed for the second rule the restricted quadratic is irreducible, and for the first the two heights at a change of height \(\le L\) are both \(\le L\). The same argument gives the required conductor equalities.

\proofstep{1}{Normalized expressions over \(P\)}\hypertarget{proofstep:6349022}{}  Write \(C,M\) for the coefficient and actual label of \(S\) at \(\psi_P^\circ\), including any scalar shift. For a quadratic use the genuine central and principal action, including the unramified-induction sign on the ground valuation. Write \(N_C,\tr_C\) for its norm and trace, also when \(c=1\). The product of roots on the arithmetic side is \(w_P(Z\otimes S^\vee)\), by induction with fourth-power constant one. For \(h<D\) divide this by \(w_P(Z)^c\). The result is
\begin{equation}\label{eq:calculation-178}
\fitmath{.86\linewidth}{\frac{\psi_P^\circ(-4\tr_C C)\,M(s^4F(C))}
       {\lambda(H_P(G))},\qquad H_P(W)=N_C(1-C/W).}
\end{equation}
For \(h>D\) divide by \(w_P((1+\eta^{-1})\otimes S^\vee)^2\), the product of the squared quadratic reference roots. Write \(a_C=N_C(-s C)\). The result is
\begin{equation}\label{eq:calculation-179}
\fitmath{.86\linewidth}{\frac{\psi_P^\circ(c(\tr_K G+2H))\,
       \eta^{-2}(N_C(1+H/C))\,
       M\big(F(C)/(C(C+H))^2\big)}
      {\nu(a_C)\omega(N_{P/F}a_C)\lambda(H_P(G))},
                \qquad H_P(W)=N_C(1-W/C).}
\end{equation}
In particular \(v_Pa_C=-c(i+h)\). These are the lower and upper compact resultants of the odd row used in \eqref{calc:25}, Proposition~\ref{calcs:D6.1}, with the high standard divided out in \eqref{eq:calculation-179}; \(1,\eta^{-1}\) use \(0,-H\). To check the scale, passing from \(\psi_P^\circ\) to
the raw trace multiplies a virtual quotient by its
determinant at \(s^{-1}\). Below \(D\) this determinant
is \((\det S)^{-4}\), giving the factor \(M(s^4)\).
Above \(D\) put \(d_Z=(\det Z)\eta^2\). The determinant
of the quotient is \(d_Z^c\), so its scale combines with
the lower central evaluation \(d_Z(N_C(-C))^{-1}\) to
give \(d_Z(a_C)^{-1}\). The two copies of the line
\(\eta^{-1}\) in the reference contribute
\(\eta^{-2}(N_C(1+H/C))\) after division. Thus the
unramified factor is \(\nu(a_C)^{-1}\), with exponent
\(c(i+h)\) on a uniformizer.

The identical formulas apply to \(Z_1+Z_2\) of Lemma~\ref{calc:255ul}, with \(F_*\), the sum of the two traces and the product of the two labels. We use \(\omega=\alpha_1\alpha_2,\ \nu=1\), by the determinants. In \eqref{eq:calculation-178} also replace the reference root by \(w_P(Z_1)w_P(Z_2)\) before raising. Here we use the signed unequal quadratic formulas of Proposition~\ref{calc:303b} and the proof of Proposition~\ref{calcs:A2.6}. For clarity, for a lower coefficient \(y\) and a higher \(x\) the root divided by the higher standard to the lower rank is the phase at \((\dim x)\tr y\) divided by the lower action at \(N_x(x+y)\) and the higher action at \(N_y(1+y/x)\). A shift on the lower core can first be put on the higher input. Dividing by the old standard uses \eqref{eq:calculation-315} for the shift, and norm transitivity recombines its character with the lower label. Thus the formula uses the full shifted coefficients on both sides. A sum of lines uses the individual formulas. For an unramified inducing field use induction and the line formula after unramified restriction; the restriction of an odd higher standard contributes its unramified sign, which is exactly the sign on the valuation in the lower central action. With an integral scalar shift dominating the higher core the corresponding standard Swan is even; the same assertion holds by moving the scalar and the same norm multiplication. For two unramified inductions the restriction splits into lines. This checks the use also when one \(D_j\) is integral. We use the split tests only after tame scaling so that \(h\) is strictly on the indicated side of both \(D_j\).

\proofstep{2}{Normalized expressions over \(E\)}\hypertarget{proofstep:6352235}{}  In the lower case take the label changes \(\alpha_\ell\) at \(\gamma\) of the listed minimizing tests, and let \(X_\ell\) be ordinary on grades \(>R/2\) with heights \(<R\). By \eqref{calc:267a} the answer divided by the marked root to power \(c\) is
\begin{equation}\label{eq:calculation-180}
\fitmath{.86\linewidth}{\frac{\psi_E^\circ(-2\sum_\ell X_\ell)
           \prod_\ell\alpha_\ell(\gamma^2(n-pX_\ell+X_\ell^2))}
        {\Lambda(H_E(g))},\qquad
                      H_E(Y)=\prod_\ell(1-X_\ell/Y).}
\end{equation}
For the upper case first suppose the quadratic tests have Swan \(m\). We use \eqref{calc:267a} if the ordinary groups agree, otherwise \eqref{calc:270b}, \eqref{calc:270e}, writing \(\alpha_\ell=\theta_\ell^{-1}\) in the latter case. Now \(X_\ell\) has height \(d'>R\), ordinary for \(\alpha_\ell\) on grades \(>d'/2\). Put \(B=\prod_\ell(-\gamma X_\ell)\). The result divided by the product of squared reference roots is
\begin{equation}\label{eq:calculation-181}
\fitmath{.86\linewidth}{\frac{\psi_E^\circ(c p)
       \prod_\ell\alpha_\ell(1-p/X_\ell+n/X_\ell^2)}
        {\omega(B)\Lambda(H_E(g))},\qquad
                 H_E(Y)=\prod_\ell(1-Y/X_\ell).}
\end{equation}
This is the upper scalar formula for \(\rho\). For unequal depths take instead just \(1/\omega(B)\) by \eqref{calc:275a} and the variation in the proof of \eqref{calc:274a}, with \(B\) the product of the quadratic norm endpoints there. For a split test use \eqref{calc:258a} and the product of the two scalar endpoints. In these cases set \(H_E=1\).

The same normalized formulas on replacing \(g,\Lambda\) by \(g_1,g_2,\alpha_1,\alpha_2\) from Lemma~\ref{calcs:F1.12} are exactly the products for the two quadratic sources. Indeed \eqref{calc:268b}, \eqref{calc:270e} give their variations, with the second-input sign squared, and the unequal variations are the same single field evaluations. After scaling, all low \(X_\ell\) are strictly lower and all high \(X_\ell\) strictly higher than both \(S_j\) by increasing margins. The quadratic pair result therefore proves the split equalities \eqref{eq:calculation-178}=\eqref{eq:calculation-180}, \eqref{eq:calculation-179}=\eqref{eq:calculation-181} with the modifications just indicated. These equalities need no relation between the two choices of \(\alpha_j\) at their fixed ordinary coefficients.

\proofstep{3}{Transfer by one extra principal argument}\hypertarget{proofstep:6354640}{}  In the high comparison first multiply both sides by \(\omega(N_{P/F}a_C)\), and omit \(\nu(a_C)^{-1}\) on the target arithmetic side. Thus replace \(H_E\) by \(B H_E/N_{P/F}a_C\) in the high case. What remains to prove has just one variable label argument \(H_P(G)\) and one \(H_E(g)\). The former is principal in both cases. Over an odd tame tower first choose a product of low factors cancelling \(H_P(G)\) exactly, by Proposition~\ref{calcs:F1.14}. Multiply the proposed equality by the corresponding signed low identities Proposition~\ref{calc:255um}, taking the factors on the sides on which their labels occur with inverse power. Their split versions are \eqref{eq:calculation-169}.

Scale once more by an arbitrarily large odd tame ramification degree. All fixed arguments, coefficients and labels in these expressions have the required power rule. For the quadratic inputs use Lemma~\ref{calcs:F5.3} and the principal and central norm lift in Proposition~\ref{calcs:A2.8}. The ordinary representative for \eqref{calc:270b} works after scaling by the norm calculation of Lemma~\ref{calcs:F5.3}: on the scaled intersection the multiplier discrepancy times the increment reaches the ordinary grade, and the quotient is the norm pullback there. An extension off that intersection is immaterial. In \eqref{eq:calculation-178} the argument of \(M\) is a ground element times a principal unit, since \(h<D\); in \eqref{eq:calculation-179} it is principal. Thus only these actions need transfer on the testing algebra. Unequal scalar and quadratic endpoints commute with scaling. Thus the power law used here follows from the two quadratic
calculations alone, also in the range \(u<m\).

Now vary \(p\) and \(F_t\) as in Proposition~\ref{calcs:F1.13}. We use the four additional pairs there to keep the total first argument 1 modulo \(F_t\). This works also in the high case. In the coordinate \(T=1/(\pi_P^h W)\) of that lifting calculation (here its auxiliary height is separately chosen just below \(D\)), the factors \(1-W/C\) have negative powers of \(T\). Their coefficients have increasing positive orders by the strict upper gap. Choose the auxiliary height so its gap below \(D\) increases more slowly than every fixed positive scaled gap. Each inverse \(T\) in the moving algebra costs at most four times this auxiliary gap. Thus the normalized difference divided by \(T\) is still small and the derivative is the same Vandermonde. Equivalently lift the desired quotient of the low factors by \(H_P\) in the moving algebra. At zero the extra pairs cancel. As in Proposition~\ref{calcs:F1.13}, replacing \(F_t\) by \(F_*\) leaves the total argument ordinary with increasing margin, by division in the reciprocal variable (or the forward variable for the high factors; the normalized constant term at weight \(D_2\) costs only a bounded amount).

The calculation \eqref{eq:calculation-173} for this product is unchanged on the low factors. The extra term for \(H_P\) is
\begin{equation}\label{eq:calculation-182}
\fitmath{.86\linewidth}{\begin{cases}
  \tr_C(C\Delta(C)),& h<D,\\
  \tr_C(C\Delta(C))+
       c(\tr_{F_*}W-\tr_{F_t}W),& h>D .
 \end{cases}}
\end{equation}
Indeed \(W\,d\log(1-W/C)\) has coefficient \(1+C/(W-C)\), so there is now a residue at infinity. Take the sum over the testing conjugates. At the inner evaluation \(\Delta(C)\) has order \(\ge D/2-10>h/2\), and at the outer evaluation it gains in addition \(h-D\), by monicity. Thus \eqref{eq:calculation-182} is exactly the change of the \(M\)-factor and, in the high case, the trace prefactor. The previous annulus proof applies since \(H_P-1\) has increasing positive weight on both boundaries. This removes \(F_*\) entirely.

\proofstep{4}{Ordinariness of the second argument}\hypertarget{proofstep:6358455}{}  At nonzero \(t\) the first side is now independent of the two split labels. On varying each \(\alpha_j\) independently through all changes of height \(\le S_j/2\), the only affected term is the evaluation on the total second argument, say \(H_{\rm tot}(g_j)\). Hence it belongs to \(U_E^{>S_j/2}\). This proves also that the constant multiplier of the high argument is a principal unit, since all its variable factors are principal. Reduce \(H_{\rm tot}-1\) modulo \(Y^2-pY+n\) to \(a+bY\). All coefficients are regular in the perfected digits even at zero: the inverse of \(Y\) uses the fixed \(n\), and all other inverses are principal. From the two evaluations and \(v_E(g_1-g_2)=-S_1\) we get
\(v_E a,\ v_E b-R>R/2-2 .\)
The same inequalities hold at zero since all nonzero residue parameters in arbitrarily large unramified extensions satisfy them. At zero the coefficients come from the field before the last tame scaling, the additional pairs cancelling. The target value has order strictly above \(R/2\): the unscaled \(R/2\) is an odd quarter and the valuation lattice there has step \(1/2\). Thus the whole second label is the ordinary trace, on both the generic and specialized algebras. In this reasoning the constant multiplier of the high argument has no dependence on the split labels, and its being principal follows before reducing the rational expression.

\proofstep{5}{Descent with one odd tower}\hypertarget{proofstep:6359894}{}  At \(h>D\) after the indicated normalization every multiplicative argument is principal, including \(B/N_{P/F}a_C\) by the variation just proved. At \(h<D\) the only potentially unrestricted quotient of constants in \eqref{eq:calculation-178}, \eqref{eq:calculation-180} is
\begin{equation*}
\fitmath{.987\linewidth}{M(A_0)/\prod_\ell\alpha_\ell(B_0),\qquad
           A_0=s^4F(0),\quad B_0=\gamma^2 n .}
\end{equation*}
Here \(M\) on the base is the determinant of \(S\), also for the unramified quadratic type with its valuation sign. By \eqref{eq:calculation-166} at zero, \(A_0\equiv\mathcal{W}(B_0)\) at least modulo principal units. Choose \(a\in F^\times\) with \(B_0^2/a\) principal, possible by total ramification of \(E/F\). Then \(A_0^2/a\) is principal too by the multiplicativity, ground restriction and filtration in \eqref{eq:calculation-165}. On \(F^\times\) the characters \(M\) and \(\prod_\ell\alpha_\ell\) coincide. For a single inducing change this is the equality of central changes. For the pair \(Q,Q\kappa\) both restrictions are \((\det Q/\det T)^2\): use \(N_{P/F}x=x^2\) for \(x\in F^\times\), \(\det T=\kappa\,\chi|_{F^\times}\) and \(\kappa^2=1\). Thus the square of the displayed quotient has 2-power order, and so does the quotient itself. Each auxiliary factor from \eqref{eq:calculation-171} is already 2-primary after combining its two fixed-label evaluations, by \eqref{eq:calculation-163} and \eqref{eq:calculation-172}.

Remove these fixed leading arguments from the variable evaluations. The remaining principal variations are polynomial trace phases as in Proposition~\ref{calcs:F1.13}. A constant of 2-power order can itself be put under the absolute unramified trace by surjectivity of the trace on the unramified integers, with the correct power in every extension. Specialize by the same Teichm\"uller sum as there. In descending to the original field the remaining discrepancy is 2-primary by the preceding calculation, so a single odd power suffices. Restoring \(\nu(a_C)^{-1}\) proves \eqref{eq:calculation-177}. This argument removes the separate coprime tower choice here.
\end{proof}

\section{Comparison across the two slopes and recovery of the coefficients}\label{sec:group-F1.16}\runningguide{Part \thepart\quad\S\thesection\qquad Comparison across the two slopes and recovery of the coefficients}

We follow the ordinary coefficient across the two slopes. The
determinant fixes the common normalization, which allows us to
recover the principal character from the two restrictions.

\subsection{The two slopes and the fourth-power identity}

\begin{lemma}[Crossing the two slopes with a moving test]\label{calcs:F1.16}\label{calc:255up}
In the setup of Proposition~\ref{calc:255uo}, after the indicated odd tame scaling, a single moving test gives an exact factorization of the ordinary quartic polynomial into the two quadratic coefficient norms, together with the shallow norm congruence displayed below. The comparison retains the middle digits at the crossing and descends by odd powers to the original base.
\end{lemma}
\begin{proof}
We resolve the valuation ambiguity of Proposition~\ref{calc:255uo} by a moving test. We keep the exact shallow argument when reconstructing the polynomial; replacing its linear term inside a norm adjoint can lose a middle digit at this crossing.

After a sufficiently large odd tame scaling arrange
\begin{equation*}
\fitmath{.987\linewidth}{D=k-1/4,\quad k=2h_*,\qquad
 S_1=2k-L=R+1/2,\quad S_2=2k-L-1=R-1/2,\qquad d_2=k-1/2 .}
\end{equation*}
Besides the odd Galois towers already used, one preliminary totally ramified tame cubic is allowed. The last paragraph explains the polynomial lift and the odd descent; its normal closure is not used to cancel a sign. All strict original margins are taken large. Put
\begin{equation*}
\fitmath{.987\linewidth}{z=[t]\pi_P^{-k},\qquad X=\ell\phi(z),\qquad
 p_t=p+X,\qquad n_t=n.}
\end{equation*}
On \(U_P^{h_*+1}\) prescribe
\(\beta(1+y)=\psi_P^\circ(zy)\).
This is a character trivial on \(U_P^{k+1}\), since
\(2(h_*+1)>k\). Extend it one grade at a time by
Step~2 of the proof of Lemma~\ref{calc:255uu}. That argument
uses only the multiplication on principal units and the trace
on the residue field. It applies to the fixed field \(P\)
without the hypothesis \(u\ge m\) of that lemma. Choose the
free digits so that the extension is trivial at \(t=0\), and
give it value one on the uniformizer and residue lifts.
This gives regular digits for the inducing change.
For the compact change \(\alpha\) use
\eqref{eq:calculation-163}. Here \(S_1=2k-L=R+1/2<m/2\)
after dilation. Replacing \(D,R\) by \(k,S_1\) in the
proof of Lemma~\ref{calc:255uj} preserves all its strict
bounds, since the changes are \(1/4,1/2\) and the margins
grow under dilation. In particular \(\alpha\) is trivial at
zero. The compact distance at \(t\ne0\) is \(S_1\). The original trace \(p\) has order greater than \(-S_2\) with increasing margin.

For \(t\ne0\) split \(Y^2-p_tY+n\) as in Lemma~\ref{calc:255ul}, with roots \(g_1,g_2\) and true labels \(\alpha_1,\alpha_2\). Then
\(c_1=g_1-X=p-g_2,\ c_2=g_2\)
have order \(-S_2\), with the same leading residue, and are ordinary coefficients of \(\alpha_1/\alpha,\alpha_2\). The two ordinary cutoffs agree. The parameters \(Z_1/\beta,Z_2\) over \(P\) are odd quadratic of depth \(d_2\): the pair calculation gives Swan \(L+S_2=2k-1\), while the conjugate ratio of \(\chi\beta\) still has height \(L\). A split difference above \(L\) would have even Swan.

There is a monic \(F_t\), regular in perfected residue digits with \(F_0=F\), such that, for legitimate ordinary coefficients \(C_1,C_2\) of these two odd quadratics,
\begin{equation}\label{eq:calculation-183}
\fitmath{.86\linewidth}{F_t(W)=N(W-z-C_1)N(W-C_2)\qquad(t\ne0),}
\end{equation}
and
\begin{equation}\label{eq:calculation-184}
\fitmath{.86\linewidth}{s^4F_t(z)\equiv
 \mathcal W\bigl(\gamma^2(n-pX)\bigr)\pmod{U_P^{h_*+1}}.}
\end{equation}
Thus the error in \eqref{eq:calculation-184} is at least \(h_*+1\): the congruence includes the entire grade \(h_*=k/2\).

\proofstep{1}{The finite middle-sum identity}\hypertarget{proofstep:6365099}{}  Let \(Q\) be a quadratic refinement of a nondegenerate pairing \(B\) on a finite binary vector space, with \(Q(x+y)=Q(x)Q(y)B(x,y)\). Let \(e\) be its characteristic vector, defined by \(B(x,e)=B(x,x)\), and let \(\mathcal G(Q)\) be the normalized sum of \(Q\). For every linear character \(\vartheta\),
\begin{equation}\label{eq:calculation-185}
\fitmath{.86\linewidth}{\mathcal G(Q)^2=Q(e),\qquad
 \frac{\mathcal G(Q\vartheta)^2}{\mathcal G(Q)^2}=\vartheta(e).}
\end{equation}
Indeed \(Q(x)^2=B(x,x)^{-1}\); substituting \(x,x+y\) into the square of the sum leaves only \(y=e\) by orthogonality. This also proves the second equality. For a line of height \(k=2h_*\), a change \(\beta_0\) through height \(h_*\) therefore changes its squared Tate root by evaluation at the squared ordinary coefficient times \(1+e\), including the characteristic digit at grade \(h_*\). This identity is independent of the fourth-power comparison below.

\proofstep{2}{Exact measurements on outer residue classes}\hypertarget{proofstep:6366092}{}  Start with any actual coefficients \(C_j\) and let \(F_*\) be their product in \eqref{eq:calculation-183}. Take a probe \(w\) of height \(k\) with leading residue different from \(0,t\), and a true line \(\beta_w\) ordinary there above \(h_*\). Its compact coefficient change is \(X_w=\ell\phi(w)\). Both compact distances to the split sources are \(S_1\), which is odd. Vary \(\beta_w\) by every \(\beta_0\) of height at most \(h_*\). Since \(h_*<L\) and \(h_*<S_1/2\), the two compact factors give exactly
\(\beta_0(\mathcal W(\gamma^2(n-p_tX_w+X_w^2)))\)
by \eqref{eq:calculation-165} and the true quadratic formula.

On the arithmetic side both twists are high scalar twists, with coefficients \(z-w,-w\). Formula \eqref{eq:calculation-185}, including both characteristic digits, gives their joint variation as
\begin{equation}\label{eq:calculation-186}
\fitmath{.86\linewidth}{\beta_0\bigl(s^4F_*(w)
                 (1+e_{z-w})(1+e_{-w})\bigr).}
\end{equation}
For \(V=z-w,-w\) the reference is the square of
the Tate root of the line at \(sV\). The change of its inverse
character by \(\beta_0\) supplies
\(\beta_0((sV)^2(1+e_V))\), and the field factor supplies
\(\beta_0(N(1+C_j/V))\). Together these give
\eqref{eq:calculation-186}. In grade \(h_*\) use residue
coordinates \(x,y\) and put \(v=\overline{\pi_P^kV}\).
The polar is
\[
 (-1)^{\Tr_{k_P/\mathbf F_2}(\lambda vxy)}
\]
for a fixed nonzero \(\lambda\) from the additive character.
Invariance of the trace under squaring gives
\(\overline{\pi_P^{-h_*}e_V}=(\lambda v)^{-1/2}\).

The exact compact argument in this measurement has a regular representative even at the excluded residues. Write it as \(a_0+a_1\gamma\), of P-weight at least \(l_0=-4k-4i\). Its corrected affine image is \(a_0+a_1B\) plus the adjoint of \(a_0a_1\) on
\(v_Py\ge-l_0-i-h_*-1\), one grade larger than needed at an outer probe. This supplies the additional absolute digit used at the crossing below. As in \eqref{eq:calculation-168}, substitution of \(a_1y\) in \eqref{eq:calculation-162} gives order at least \(A-h_*-1>A/2\) after the large scaling; for a ground ratio of height \(h>m/2\) the corresponding bound is at least \(2h-i-h_*-1>(2h-i)/2\). The norm pairing is additive on this fixed lattice. Taking its trace dual in a fixed basis gives regular perfected digits, without any division by a varying leading coefficient. In particular \(\phi(w)\) is retained in the affine argument throughout this step.

Divide this representative by \(s^4\) and remove the two grade-\(h_*\) corrections in \eqref{eq:calculation-186}. In those corrections alone the leading polynomial is \(w^2(w-z)^2\). For \(a=\overline{\pi_P^k w}\) the combined correction to
the scaled monic in the last digit is consequently
\[
 \lambda^{-1/2}
 \bigl(a^2(a-t)^{3/2}+a^{3/2}(a-t)^2\bigr).
\]
This polynomial in the square roots extends to \(a=0,t\).
Only its values away from these two points were used in
the measurement, which determines \(F_*(w)\) through grade \(h_*\) at weight \(-4k\).

Choose four fixed distinct nonzero leading residues and interpolate the monic. The normalized Vandermonde has unit determinant. Away from these residues and zero this produces a regular monic whose coefficient errors have relative weight at least \(h_*+1\) at \(-k\). At an omitted nonzero residue use four other probes. The two interpolations agree through the same precision off a finite set over arbitrarily large residue extensions, hence everywhere by polynomial identity. The same argument gives independence of the probes at zero.

\proofstep{3}{The value at zero}\hypertarget{proofstep:6369299}{}  The recovered outer value through grade \(h_*\) depends only on the probe coefficient and the fixed data. A different extension of \(\beta_w\) at fixed coefficient has height at most \(h_*\), precisely the characters varied in the measurement; the characteristic digit is uniquely specified by its polar. Consequently the measurements at zero are covariant for every probe under the last odd Galois scaling group. Four probes and the unit Vandermonde give invariance of each recovered coefficient modulo relative weight \(h_*+1\) at \(-k\). Average the specialization over that odd group; its difference from the unaveraged one retains this bound.

Here is the comparison with the original polynomial, without applying Lemma~\ref{calcs:F1.11} at an outer probe. At every nonzero parameter the interpolated polynomial differs from the product by weight at least \(h_*+1\) at \(-k\), hence by at least \(h_*\) at \(-D\). The polynomial constructed in Proposition~\ref{calcs:F1.13} differs from that same product by weight at least \(D/2-10\). The coefficients of both reconstructed polynomials are regular, so their coefficient congruence specializes to zero. The latter polynomial is exactly \(F\) there. Averaging preserves this bound.

For each degree \(i\), an invariant coefficient difference at the last ramification scale \(r\) has excess \(r(v_P\Delta a_i+(4-i)D_{\rm old})\). The old cutoff \(D_{\rm old}/2\) is an odd eighth and is separated from this coefficient lattice by at least \(1/8\). For sufficiently large \(r\), the bounded-loss comparison therefore forces excess at least \(D/2+r/8\), exceeding \(h_*+2\). The change of weight between \(-D\) and \(-k\) costs at most one grade. Thus the averaged specialization agrees with the embedded \(F\) to that precision; the unaveraged-minus-averaged part remains of weight at least \(h_*+1\). Adding the constant coefficientwise difference at zero makes the specialization exactly \(F\), while preserving the required error bound \(h_*+1\) everywhere.

\proofstep{4}{Fixing the last crossing digit}\hypertarget{proofstep:6371355}{}  At the particular probe \(w=z\), use only changes of height at most \(h_*-1\). They are trivial on the middle grade of the high scalar factor and on the ordinary group of the other odd quadratic. The same true comparisons therefore give agreement of \(s^4F_t(z)\) and \(\mathcal W(\gamma^2(n-pX))\) below grade \(h_*\). Both have fixed order \(-4k-4i+1\) and fixed leading digit. We use the fixed-lattice representative of \(\mathcal W\) above and put
\(R_t=s^{-4}\mathcal W(\gamma^2(n-pX))-F_t(z)\).
Its digit at P-order \(-4k+h_*+1\) is regular. Add that digit, modulo the next P-grade, to the constant coefficient of \(F_t\). This correction has relative weight \(h_*+1\) at \(-k\), and forces \eqref{eq:calculation-184} through grade \(h_*\) inclusive.

This correction can be chosen zero at the special parameter. There \(z=0\), so the discarded linear-term issue does not arise: only the constant adjoint \(d_0\) is used. Choose it on the enlarged lattice of Proposition~\ref{calcs:F1.13}. Before the last scaling put \(c_0=-l-i-D/2\), a nonintegral cutoff with denominator eight. Under a tame scaling of degree \(r\), a test increment of order at least \(rc_0-C\), for any fixed allowance \(C\), has trace in the original lattice \(\pp_P^{\lceil c_0\rceil}\) once \(r\) is sufficiently large. The cross traces in the norm comparison vanish by \(r(A-D)/2-C>0\), as detailed below. Hence the embedded \(d_0\) is valid on this slightly enlarged test lattice. The required crossing cutoff differs from the scaled cutoff by only \(1/8\), since \(D/2=h_*-1/8\). Choose the regular adjoint representative to take this embedded value at zero. It gives \(s^4F(0)=\mathcal W(\gamma^2n)\) through grade \(h_*\), so the new constant correction preserves \(F_0=F\).

\proofstep{5}{Exact legitimate factors and the principal argument}\hypertarget{proofstep:6373162}{}  The approximation just constructed differs from \(F_*\) by weight at least \(h_*+1\) at \(-k\). On either disc \(W=z+C\) or \(W=C\), with \(C\) of order \(-d_2\), the opposite quadratic has constant dominant term of order \(-2k\). The loss relative to the local quadratic is one grade. The resulting precision is at least \(h_*>d_2/2=h_*-1/4\). More explicitly, scale the variable to \(U=\pi_P^k W\)
and the monic by \(\pi_P^{4k}\). The two monic factors of
the scaled \(F_*\) reduce to \((U-t)^2,U^2\), which are
coprime. Uniqueness of monic Hensel factorization modulo
\(\pp_P^{h_*+1}\) gives that same coefficient precision
for each factor of the scaled \(F_t\), also after translating
the first by \([t]\). At the local weight \(1/2\) in this
coordinate the linear and constant coefficients thus have
relative precisions at least \(h_*+1/2\) and \(h_*\),
respectively. Both exceed \(d_2/2\), so by ordinary alignment
as in Proposition~\ref{calcs:F1.14} these are representatives
of the actual two odd quadratics, proving \eqref{eq:calculation-183}. The last crossing adjustment has the same error bound and is harmless for this conclusion.

We also need \(F_t(W)=W^2(W-z)^2+F(0)\) to increasing relative precision in the principal relation. The traces of the two \(C_j\) have heights strictly below \(k\), with increasing margins. Indeed their determinants have heights at most \(\max(L,i,S_2-i)\); reading the determinant on the ordinary subgroup supplies the trace to its cutoff, also strictly below \(k\). Write \(n_j=NC_j\). Use the same change \(\beta_0\)
of height at most \(h_*-1\) at the tests \(T_\alpha,T\)
against the first and second source respectively. By
\eqref{eq:calculation-165} its compact change is the same
at both tests, say \(\alpha_0\). The central signs in
\eqref{calc:268b} change by the same value at \(-1\), so
they cancel in the quotient. Since \(h_*-1<d_2/2\)
and \(h_*-1<S_2/2\), the ordinary measurements give
\[
 \beta_0(n_1/n_2)=
 \frac{\alpha_0(\gamma c_1)}{\alpha_0(\gamma c_2)}
       =\beta_0(\mathcal W(c_1/c_2)).
\]
Here the common \(s^2\) cancels. Now \(c_1/c_2=-1+p/c_2\)
agrees with one to increasing precision, since both
\(v_E(2)\) and \(v_E(p/c_2)\) grow. As \(\mathcal W\)
is filtered through \(h_*-1\), the same holds for
\(n_1/n_2\) by character separation.

Next test both sources at \(T\), multiplying the two changes.
The signs cancel again. The high scalar contributes no
middle digit at these heights and \(g_1g_2=n\). Thus
\[
 \beta_0(s^4 F_t(0))=\beta_0(\mathcal W(\gamma^2 n))
                    =\beta_0(s^4F(0)).
\]
The last equality is \eqref{eq:calculation-166} at zero.
This fixes the constant to increasing relative precision.
In the expansion of the two factors the nonconstant norm
terms are \((n_1+n_2)W^2-2zn_2W\), apart from terms
involving a trace. Both gain increasing weight since
\(n_1/n_2\) approaches one and \(v_P(2)\) grows.
This proves the estimate, including at \(W=z\), where the
constant has weight just one grade above \(-4k\).

\proofstep{6}{The optional cubic and odd descent}\hypertarget{proofstep:6375031}{}  The condition \(4D\equiv7\bmod8\) is arranged using the degree-three radical and the existing odd towers: multiplication by \(3\) and \(-1\) generates the odd residue classes modulo eight. Only the radical of degree three is used; the normal closure may have even residue degree and supplies no power cancellation.

The embedded polynomial \(F\) is valid over this cubic. For its norm adjoints use the tame normal closure only to estimate a sum: norm of a trace minus trace of a norm is the sum of the conjugate quadratic cross traces. If \(v_Fh_a\ge l+m/2+aD\) and the enlarged test lattice has lower order
\(c_K\ge-rl-ri-rD/2-arD-C\), each such cross pair has tame-field order at least
\(r v_Fh_a+c_K+ri/2\ge r(A-D)/2-C>0\).
For the preliminary cubic use \(C=0\). A fixed positive allowance \(C\) is used only after the arbitrarily large final composite dilation; then both the displayed positivity and the trace cutoff hold. Indeed the tame trace of an increment reaches the original adjoint lattice, whose cutoff is nonintegral with denominator eight, so that fixed allowance is absorbed by the final dilation. Thus the embedded adjoints work with the same affine coefficients. The quadratic input and mark have embedded ordinary coefficients by the local rank-two tame calculation; their principal actions are norm pullbacks. Any common valuation correction cancels in the quotient of the changed test label by the original label, both at the same ordinary field. Further odd Galois scalings over the cubic supply the invariant coefficient comparison above. No power is canceled using the normal closure.

Perform the initial low-factor generation over the original odd Galois tower before the optional cubic. Its embedded identities have the cube rule: their scalar lines are norm pulled back, their changed/original test-label quotient has the same rule, and the remaining field arguments are principal. The four extra cancelling pairs are identical in pairs at zero. After removing them, both normalized fourth-power field arguments are principal and \(\eta(q)\) is a principal character value. The resulting identity therefore descends by the odd degree three, as well as by the preceding odd tower. No arithmetic restriction theorem for an arbitrary quartic, and no cancellation of an even power, is used here.
\end{proof}

\begin{proposition}[The fourth-power identity and the inducing determinant]\label{calcs:F1.17}\label{calc:255uq}
Keep Proposition~\ref{calc:255un}, Proposition~\ref{calc:255uo}. Then
\begin{equation}\label{eq:calculation-187}
\fitmath{.86\linewidth}{{\qquad \nu^{\,4D+4i}=1 .\qquad}}
\end{equation}
Consequently there is exactly one choice of the unramified twist of \(Z\) satisfying the marked normalization and \(\nu=1\). With this choice Proposition~\ref{calcs:F1.15} has no discrepancy at all.
\end{proposition}
\begin{proof}
The proof below uses the characteristic digit of two genuine middle sums. Ignoring these sums would give an incorrect ordinary test at the split specialization.

\proofstep{1}{The absolute relation on the punctured disc}\hypertarget{proofstep:6378170}{}  We apply Lemma~\ref{calc:255up}. At nonzero \(t\) take the two true quadratic sources \(T_{\alpha_j}\), test each at both \(T,T_\alpha\), multiply and square. In the following \(W\) in a label means evaluation at \(G_1,G_2\) with product of labels denoted by \(\lambda_*\); \(Y\) similarly means \(g_1,g_2\) with \(\Lambda_*=\alpha_1\boxtimes\alpha_2\). Then the actual equality is
\begin{equation}\label{eq:calculation-188}
\fitmath{.86\linewidth}{\frac{\psi_P^\circ(4\tr_{F_t}W-8z)\,
             \beta(s^4 F_t(z))^2}
      {\lambda_*\big((s^2 W(W-z))^2\big)}
 =
 \frac{\psi_E^\circ(4p_t-4X)\,\alpha(\gamma^2(n-pX))^2}
      {\Lambda_*\big((\gamma^2 Y(Y-X))^2\big)}
                       \mathcal{G}_1^2\mathcal{G}_2^2 .}
\end{equation}
For the first side the two odd standards are those at \(C_1,C_2\). The other two are the high twists by \(\beta,\beta^{-1}\), with lower coefficients \(C_1,C_2\), respectively. We apply the ordinary upper scalar ratio, retaining the higher standards. The two higher references give \(w_P(\beta)^2w_P(\beta^{-1})^2=1\); equivalently the two normalized middle factors of the opposite scalar coefficients cancel after squaring. Using \(\lambda_1=\lambda_{C_1}(\beta\circ N)\) and \(\lambda_2=\lambda_{C_2}\) gives the first expression, including the raw scale. This derivation applies also when \(k\) is even. On the other side use \eqref{calc:268b} twice. The high lines have odd height \(S_1\). The two even-height lines are \(\theta_1=\alpha_1/\alpha,\ \theta_2=\alpha_2\), with coefficients \(c_j\) of Lemma~\ref{calcs:F1.16}; \(\mathcal{G}_j\) is the normalized middle sum for \(\theta_j\) after removing \(\psi_E^\circ(c_j)/\theta_j(c_j)\). The induction constants and second-input signs disappear in \eqref{eq:calculation-188}.

\proofstep{2}{Making the first argument principal}\hypertarget{proofstep:6380003}{}  In the original field take
\(q=-(s^4F(0))^{-1},\qquad v_P q=4D+4i .\)
The argument \(q(sG)^4\) is principal by the initial quartic equation. Over a preliminary odd tame tower use Proposition~\ref{calcs:F1.14} to adjoin low factors to make this argument exactly 1 in the target field. Multiply \eqref{eq:calculation-188} by the corresponding signed low identities \eqref{eq:calculation-169} in root-quotient form, so the arguments in the denominators multiply. Insert \(q\) on the first side and \(N_{P/F}q\) on the second in those arguments, inserting the prefactor \(\eta^{-2}(q)\) on the first side, by the two split determinants. Write the resulting arguments as
\begin{equation*}
\fitmath{.987\linewidth}{A_P(W)=q(s^2W(W-z))^2 H_1(1/W),\qquad
 A_E(Y)=(N_{P/F}q)(\gamma^2Y(Y-X))^2 H_2(1/Y).}
\end{equation*}
Here \(H_1,H_2\) are the products of low factors as in Proposition~\ref{calc:255um}.

After a further scaling satisfying Lemma~\ref{calcs:F1.16}, we may keep \(A_P=1\) in the algebra of \(F_t\) by adding four cancelling pairs as in Proposition~\ref{calcs:F1.13}, equal in pairs at zero. Indeed the principal-polynomial estimate proved in Lemma~\ref{calcs:F1.16} gives \(F_t(W)=W^2(W-z)^2+F(0)\) to increasing relative precision at weight \(-k\), including the constant coefficient. Reducing modulo the exact \(F_t\) and using \(q=-(s^4F(0))^{-1}\) therefore gives \(q(s^2W(W-z))^2=1\) to increasing positive order. Division by the fixed constant of order \(-4k+1\) loses only one grade. The normalized reciprocal monic at weight \(k\) has constant order \(4D-4k=-1\). This normalization does not give integral reduction. Instead use weight \(k-1\) on \(V=1/W\). The monic now has constant order \(4D-4(k-1)=3\) and reduces to the fourth power of the variable, since the two reciprocal root valuations are \(k,k-1/2\). These bounds also hold at zero, where both valuations become \(D\). In the degree-three basis in \(\pi_P^k W\), changing to \(\pi_P^{1-k}V\) uses the inverted normalized variable multiplied by \(\pi_P\). Its inverse costs at most three grades by the constant term, so the change costs a bounded number of grades in either direction. More generally, at auxiliary integral height \(h<k-1\) the inverse of the normalized reciprocal variable costs at most \(4(D-h)\) by the same division. There are only fixed finitely many such inversions in the degree-three reduction and the subsequent division by the variable. Choose this loss small compared with the growing error margins. This supplies the integral reduction for the Vandermonde lifting, including at zero. Choose the auxiliary height below \(D\) with its increasing gap sufficiently small relative to all these margins. In the normalized coordinate of Proposition~\ref{calcs:F1.13} the desired difference divided by the variable is still small, by the same constant-term bound as in Proposition~\ref{calcs:F1.14}. All inverse operations use fixed leading digits, including \(F_t(0)\), and successive lifting is regular. This proves the assertion. In particular the first denominator is exactly 1, by the exact choice of Lemma~\ref{calcs:F1.16}, not an approximate comparison of the two factors.

\proofstep{3}{The two middle sums}\hypertarget{proofstep:6383266}{}  Write \(r_0=S_2/2\). On grade \(r_0\) modulo the next grade put
\begin{equation*}
\fitmath{.987\linewidth}{Q_j(x)=\psi_E^\circ(c_jx)/\theta_j(1+x),\qquad
    B_j(x,y)=\psi_E^\circ(c_jxy).}
\end{equation*}
Then \(Q_j(x+y)=Q_j(x)Q_j(y)B_j(x,y)\), and the two nondegenerate polar pairings coincide. Let \(e_0\) on this grade satisfy
\(B_j(x,e_0)=B_j(x,x).\)
Squaring the normalized sum using the two variables \(x,x+y\) gives \(\mathcal{G}_j^2=Q_j(e_0)\) by orthogonality. Thus the product is
\begin{equation}\label{eq:calculation-189}
\fitmath{.86\linewidth}{\mathcal{G}_1^2\mathcal{G}_2^2
           =\frac{\psi_E^\circ(p e_0)\,\alpha(1+e_0)}
                    {(\alpha_1\alpha_2)(1+e_0)}.}
\end{equation}
This is independent of the lifts in the complete quotient. The common leading coefficient of \(c_j\) is a fixed nonzero multiple of \(t^{-2}\), by \(g_1g_2=n,\ g_1\sim X\). Consequently the characteristic digit of \(e_0\) is a fixed multiple of \(t\): in residue coordinates with trace pairing \(\Tr(a xy)\) it is \(a^{-1/2}\). Lift in one pure affine component, ground or ground times \(\gamma\) according to the parity of \(r_0\), with \(e_0=0\) at zero.

The arithmetic numerator in \eqref{eq:calculation-188} and all the low quotient prefactors are independent of the choices of the two split labels with their coefficients fixed. By \eqref{eq:calculation-189}, varying those labels now forces
\begin{equation*}
\fitmath{.987\linewidth}{(1+e_0) A_E(g_j)\in U_E^{r_0+1}
                                            \quad (j=1,2).}
\end{equation*}
In particular this is ordinary even for \(\alpha_1\), since \(S_1=2r_0+1\). Replace the resulting denominator by the ordinary phase with trace of \(Y((1+e_0)A_E(Y)-1)\). It is regular in perfected digits by reduction modulo the moving quadratic with fixed norm. At zero \(A_E(g)\) is also ordinary. Indeed the remainder \(a+b'Y\) of \((1+e_0)A_E-1\) has \(v_E a,\ v_E b'-R>R/2-2\) by the same two evaluations as in Proposition~\ref{calcs:F1.15}. These bounds persist at zero, where the earlier scaled valuation lattice and the odd-quarter cutoff give strict ordinariness.

\proofstep{4}{Removing poles from the character quotient}\hypertarget{proofstep:6385439}{}  The quotient of the two variable character evaluations of \eqref{eq:calculation-188} before squaring is regular by \eqref{eq:calculation-184} and the last calculation of Proposition~\ref{calcs:F1.13}: the argument \(\gamma^2(n-pX)\) has fixed odd leading digit, so the same calculation works with the full bound \(k\). The only new term in \eqref{eq:calculation-189} is \(\alpha(1+e_0)\). For ground \(e_0\) use \(\beta(1+e_0)\), ordinary since \(r_0>k/2\) by an increasing margin. For \(e_0=a\gamma\), use \eqref{eq:calculation-163} at \(1/a\) after factoring off \(a\). The two refinements are trivial since \(L+r_0>k\) and \(A-k+r_0>A/2\). The two remaining arguments are
\begin{equation*}
\fitmath{.987\linewidth}{sz\frac{asz}{1+aB},\qquad
                      \frac{a N_{P/F}(sz)}{N_{P/F}(1+aB)} .}
\end{equation*}
They are regular, with value zero at \(t=0\), as is the ordinary exponent of \(\beta(1+aB)\). Thus all the remaining phases are regular, including the characteristic digit; the two middle sums really do contribute before this specialization.

We apply the unramified trace argument of Proposition~\ref{calcs:F1.13}, using the whole quotient, and set \(t=0\). Remove the low identities, now valid by Proposition~\ref{calcs:F1.13}, Proposition~\ref{calcs:F1.14}. The equality left over is
\begin{equation}\label{eq:calculation-190}
\fitmath{.86\linewidth}{\frac{\psi_P^\circ(4\tr_K G)\,\eta^{-2}(q)}
           {\lambda(q(sG)^4)}
   =
 \frac{\psi_E^\circ(4p)}
           {\Lambda\big((N_{P/F}q)(\gamma g)^4\big)} .}
\end{equation}
Indeed at zero the two principal arguments with all low factors have precisely the ordinary evaluations just proved. To descend, both fourth-power arguments in \eqref{eq:calculation-190}, including their normalizing scalars, are principal (on the second side this follows also from the low factors). Their actions and \(\eta(q)\) have the odd power rule and are 2-primary, since \(\eta\) is trivial on residue units and takes a uniformizer to a principal character value. Hence odd descent applies directly.

By the two genuine odd standards and \eqref{eq:calculation-175}, \eqref{eq:calculation-190} says exactly \(\nu(q)=1\). This proves \eqref{eq:calculation-187}. The unramified twists preserving the marked normalization are the roots of unity of order dividing \(4D+4i\); their fourth powers run bijectively over that same group. There is therefore exactly one choice killing \(\nu\). This gives the full determinant on \(P\) and every individual and paired equality of Proposition~\ref{calcs:F1.15}. Over \(F\) the possible determinant discrepancy is now only \(1\) or \(\kappa\), a separate question.

\proofstep{5}{Ordinary precision on the two quadratic discs}\hypertarget{proofstep:6388137}{}  The two line heights \(S_1=2r_0+1,\ S_2=2r_0\)
have the same ordinary starting grade \(r_0+1\).
For the two odd quadratics over \(P\) use the centred
coefficients of depth \(k-1/2\) from step~(5) of
Lemma~\ref{calcs:F1.16}, with their transported full labels.
The factorization is used only for \(t\ne0\).

In \eqref{eq:calculation-188} the numerator involving \(\beta\) can be checked before squaring. After the shift \(G_1=z+C_1,\ G_2=C_2\), the extra argument of \(\beta\) is
\begin{equation*}
\fitmath{.987\linewidth}{N_1(s^2 G_1C_1)\,\frac{N_2(1-C_2/z)}{N_1(1+C_1/z)}
       =s^4 N_1(C_1)N_2(z-C_2)=s^4 F_t(z).}
\end{equation*}
Here \(N_j\) is the norm in the respective quadratic algebra. This identity is used only for \(t\ne0\). The two opposite high scalar references cancel by duality after squaring. In the middle sums \(Q_j(x)^2=B_j(x,x)^{-1}\) on the residue space, so the unique shift surviving the \(x\)-sum is \(e_0\) for both factors, giving exactly \eqref{eq:calculation-189}. In particular one cannot drop the characteristic digit before specializing. At zero the fourth-power identity uses the standard formulas and \(\omega(\gamma)=\Lambda(\gamma)\), and the odd exponent \(4D+4i=2m+u\) is coprime to four. This checks the valuation step subject to the stated rank-two comparisons and the ordinary-coefficient identifications.
\end{proof}

\begin{proposition}[Both inducing fields and the ground determinant]\label{calcs:F1.18}\label{calc:255ur}
There is a unique choice of the remaining extension in Proposition~\ref{calc:255uq} with the correct signed factors for every induction from \(P\) and from its unramified companion \(P'\). It has
\(\det Y=\omega_\Pi .\)
This conclusion holds throughout \(2L<u<m\). For this step we need the odd scalar converse only over a field of residue cardinality at least four.
\end{proposition}
\begin{proof}
\proofstep{1}{Even unramified lift of the construction}\hypertarget{proofstep:6390563}{}  Write \(F_2/F\) for the unramified quadratic and \(B_2=PF_2=P'F_2\). We use the lifted quadratic mark, and use \(\rho|_{W_{EF_2}}\) for the relative quadratic in \eqref{calc:269b}. Denote this compact quartic by \(\Pi_2\). We claim the restriction of \(Y\) constructed over \(F\) has the prescribed individual roots at every induction from \(B_2/F_2\) for this \(\Pi_2\).

Indeed on \(B_2\) the true restriction of the odd parameter \(Z\) has the embedded polynomial with the signed norm label of Proposition~\ref{calc:255bn}. Here \(4D\ge9\) (the strict odd interval requires \(i\ge3\)). The relative quadratic and the quadratic mark also have the embedded ordinary coefficients and signed norm labels by the unramified quadratic lifting calculation in Proposition~\ref{calcs:A2.6}. In particular relative \emph{changes} are norm lifts. The adjoints scale as in Proposition~\ref{calc:255um}, with no oddness condition for the additive calculation. The marked roots agree: the two odd standards acquire the same minus sign on squaring, and the central evaluation squares. The full determinant over the inducing field is preserved by restriction.

We justify the principal label carefully, since square values on embedded units alone would not identify it. In \eqref{eq:calculation-171} replace the principal labels by their norm lifts and use arbitrary \(z\) of the allowed height in unramified extensions. The discrepancy is a polynomial trace phase in the digits of \(z\), including inverse Frobenius powers. The two principal-label actions have this property by Lemma~\ref{calc:255tj}; for the quotient use the last display of Proposition~\ref{calcs:F1.13}. Here \(x_z\) has fixed odd leading digit because \(D\) is nonintegral and \(X\) has height \(<R\). All digits of \(z\) are free. In every odd degree the discrepancy is trivial by the canonical tame construction Proposition~\ref{calc:255un}. Apply Lemma~\ref{lem:bounded-diff}(3) to these free digits.
At fixed precision the coefficients are defined over the given
base and the constant has zero trace by evaluation at the origin.
Thus the discrepancy is trivial in every degree. This argument also works over each of the preliminary odd tame fields, using the norm rule already proved there. Thus the norm lift is the canonical principal action even after the further tame generations needed over \(F_2\). One can use the same towers of ramification degrees \(7^j,31^j\) with odd residue enlargements. By the determinant and the marked value, the full label is now the one of Proposition~\ref{calcs:F1.17}, since the valuation exponents four and \(4D+4i\) are coprime. Applying Proposition~\ref{calc:255uo} over \(F_2\) proves the claim.

\proofstep{2}{Comparing two minimizing marks}\hypertarget{proofstep:6393583}{}  Take a minimizing \(T'\) from \(P'\) by \eqref{calc:306l}, of the same least break \(i\), and write it as \(T_\alpha\) at the common ordinary coefficient. Re-mark using \(\rho/\alpha\). This is exactly the relative input by \eqref{calc:263a}, \eqref{calc:267a}, \eqref{calc:269b}: the relative scalar roots and the centre change by this twist. Repeating Proposition~\ref{calcs:F1.17} gives \(Y'\) with the required determinant on \(P'\). The lifted presentation over \(F_2\) gives the very same \(\Pi_2\), since the change of mark is the norm lift of \(\alpha\). Thus the two arithmetic restrictions to \(B_2\) have equal standards at all scalar twists by the claim and induction in rank four. Their determinants agree there. Divide both by the same \(\chi|_{W_{B_2}}\); the two resulting quartics have odd Swan \(4D\), by the marked conductor and \eqref{calc:253c} over \(F_2\). By Proposition~\ref{calc:255bm} they are identical.

The common restriction of \(Y,Y'\) is irreducible. The two ground inputs therefore differ by a character of \(\Gal(B_2/F)\), by the action on the one-dimensional intertwining space. Their determinants agree over \(F\), so the discrepancy with \(\omega_\Pi\) is trivial on both \(W_P,W_{P'}\), proving the asserted determinant. Among the two extensions from \(P\) and the two from \(P'\) there is exactly one common class: the two independent quadratic characters \(\kappa,\kappa'\) generate this group of twists, which acts freely by irreducibility on \(B_2\). This proves both individual families, and gives the same answer on changing the mark within either of these fields. In particular the two arithmetic extensions have not been identified just from their equal products.
\end{proof}

\subsection{Recovery from two coefficients}

\begin{lemma}[Two coefficients determine the invariant polynomial]\label{calcs:F1.19}\label{calc:255us}
Keep the setting of Proposition~\ref{calc:255ur}. We use \(K\)-grades divided by four, so a matrix grade is measured in \(P\)-orders. Write the ordinary monic of an arbitrary \(Z\) in \eqref{calc:253c} as
\(M(W)=W^4+A_3 W^3+A_2 W^2+A_1 W+A_0 .\)
The two coefficients \(A_0,A_2\), through relative weight \(D/2\) at \(-D\), determine all four through that weight. This uses the actual conjugation law of the extended type. Invariance of the polynomial alone would leave extra digits.
\end{lemma}
\begin{proof}
Put \(v_0=s^\sigma/s=-1+1/s\), and let \(M'\) be the monic for \(-H+v_0G^\sigma\) when \(G\) has monic \(M\). Write \(X,X'\) for their companion matrices in ascending power bases and \(E_0=X'-X\). By \eqref{calc:240a} and \eqref{calc:253c} the conjugate twist \(Z^\sigma/\eta\) is the same class. By uniqueness of the odd type, \(M'\) and \(M\) agree to relative weight \(>D/2\). Explicitly conjugacy aligns the full chains, and trace duality on orders \(>D/2\) identifies the matrices to order \(>-D/2\); expanding the minors gives this polynomial bound. The twist uses the ordinary trace of \(-H\) there since \(D>L\). The power-basis alignment is then legitimate as in Proposition~\ref{calc:255un}. The two type characters agree in that alignment: in choosing the conjugation of types one may take the old power-basis generator as cyclic vector for the new matrix, since the new powers on it agree to relative order \(>D/2\). The subsequent change of basis is itself in the ordinary group. Thus \(E_0\) has order \(>-D/2\).

Suppose two such monics have the same even coefficients to this precision but differ in an odd coefficient. By changing ordinary representatives as in Proposition~\ref{calcs:F1.14}, take the even coefficients identical. We use \(\Delta\) for differences of the two data. Put
\(c=\min_{j=1,3}\{v_P\Delta A_j+(4-j)D\}\le D/2 .\)
The index \(j\) attaining it is unique, since \(2D\) is not integral. Set \(r=4-j\). In the difference of \(M'-M\) the first term is, up to sign,
\begin{equation}\label{eq:calculation-191}
\fitmath{.86\linewidth}{H\,\Delta A_j W^{j-1}}
\end{equation}
with unit multiplier \(j\) on the residue. Indeed translation gains \(b=D-L\), further displacements gain another \(b\), and coefficient conjugation, sign errors and the ratio error gain at least \(i>b\). It follows that \(c+b>D/2\), and \(\Delta E_0\) has relative order \(c+b\) at weight \(-D\).

Test the character identity on \(f(X')\), where
\begin{equation*}
\fitmath{.987\linewidth}{f(W)=1+xW^r,\qquad v_P x=rD+l,\quad l=L-c>0.}
\end{equation*}
This order is integral by the definition of \(c\). For each of the two monics the identity is
\begin{equation}\label{eq:calculation-192}
\fitmath{.86\linewidth}{\psi_P^\circ\!\left(\tr X\big(f(X')f(X)^{-1}-1\big)\right)
 =
 \psi_P^\circ\!\left(\tr X
       \big(f^\sigma(v_0^\sigma X-H^\sigma)f(X)^{-1}-1\big)\right)
                      \eta(\det f(X'))^{-1}.}
\end{equation}
In fact the transported original action gives the left after dividing by the original value at \(f(X)\). The conjugate action uses \(-H^\sigma+v_0^\sigma X\) on returning to the old coefficients. Here \(H^\sigma=-H/v_0\), so the constant displacement has the same leading digit as \(H\), and the linear coefficient differs from 1 by order at least \(i\). Both matrix increments are ordinary: the displacement of \(f\) in the second gains \(l+b=D-c>D/2\) (the quarter weights exclude equality), and in the first it gains \(l+D/2\).

Take the quotient between the two monics. In the second trace the only possible term is
\(r x H\,\Delta\tr(X^r)\)
up to sign in the residue. Its weight is at least \(-D+l+b+c=0\). All further displacements gain \(b\), denominator increments gain \(l\), and coefficient and sign errors gain \(i-b\). Meanwhile the determinant quotient in \eqref{eq:calculation-192} differs from 1 to order at least \(l+c=L\), with first term \(x\,\Delta\tr(X^r)\): the prime on \(X'\) costs an extra positive gain in this difference, by \eqref{eq:calculation-191} and the bound on \(E_0\). Thus the ordinary law of \(\eta\) at \(H\) cancels exactly the second trace on the residue, as \(r\) is odd.

In the first trace, cyclicity leaves just
\(r x\,\tr(X^r\Delta E_0)\)
on the residue. The variation of the other powers against an unchanged \(E_0\) has order \(>-D+l+c+D/2=L-D/2>0\). Terms with a second \(E_0\) or denominator increment also have strict gain. The companion difference has just its last column. Multiplication by \(X^r\) moves the entry in row \(j-1\) of \eqref{eq:calculation-191} to row 3, with rows starting at zero; all other contributions have higher weight. This gives a nonzero multiple of \(x H\Delta A_j\) of order zero. Varying the leading unit of \(x\) contradicts \eqref{eq:calculation-192}. This proves the assertion.

\proofstep{1}{Count modulo unramified twist}\hypertarget{proofstep:6400349}{}  Put \(q_0=|k_F|,\ h=\lfloor R\rfloor,\ a_0=\lfloor2D\rfloor,\ B_0=4b\) (odd). For a fixed ordinary polynomial the quotient of any two allowed field labels kills the ordinary subgroup. In the identification used for \eqref{eq:calculation-192} it has the same value on
\[
 f(W)\quad\text{and}\quad f^\sigma(v_0^\sigma W-H^\sigma)
\]
for nonzero elements written in the power basis. Indeed the ordinary transport and determinant corrections are identical for the two labels and cancel. For each monomial the changes of its coefficient and the replacement of \(1\) by \(v_0^\sigma\) gain at least \(4i\) quartic grades, since \(v_P(2)\ge i\). Translation by \(-H^\sigma\) gains \(B_0=4(D-L)<4i\), exactly for an odd exponent. Hence on \(1+x\) with \(x\) of odd quartic grade \(t\) and \(t+B_0\le a_0\), the quotient of the transform by \(1+x\) has grade \(t+B_0\) with arbitrary leading digit, since the leading monomial of \(x\) has odd exponent. Thus in the \(a_0\) principal grades the number of free digits is at most
\begin{equation*}
\fitmath{.987\linewidth}{c_0=a_0-\left\lfloor (a_0-B_0+1)/2\right\rfloor .}
\end{equation*}
In addition the transform of \(W\) divided by \(W\) contributes one nonzero element of grade \(B_0\), independent of the preceding image (every principal-unit transform quotient starts strictly later). This divides the bound by two. Including residue units there are at most \((q_0-1)q_0^{c_0}/2\) choices modulo unramified twist.

For clarity, the preceding principal-unit count uses a
triangular filtration. For each admissible odd \(t\), choose
one transform quotient for each residue at grade \(t+B_0\),
taking \(1\) for the zero residue. Ordered products with these
choices are distinct modulo the ordinary subgroup by their
first differing grade. The extra quotient from \(W\) doubles
this lower bound for the subgroup killed by the label ratio,
as its grade is strictly earlier.

The two even coefficients have at most
\((q_0-1)q_0^{c_1}\) choices, where
\begin{equation*}
\fitmath{.987\linewidth}{c_1=\lfloor D/2\rfloor+
                    \lfloor -2D+D/2\rfloor-\lfloor-2D\rfloor.}
\end{equation*}
The constant has exact order \(-4D\), the second coefficient order \(\ge-2D\) with \(2D\) nonintegral. To see the rounding, write \(4D=4n+\rho\), \(\rho=1,3\). In both cases \(c_1=n\) by separating the parity of \(n\). Also \(c_0=\lfloor(a_0+B_0)/2\rfloor\) equals \(3n-2L\) or \(3n+2-2L\), respectively. Since \(h=a_0-L\), their sum is \(2h\). Each \(Z\) contributes at most two ground extensions modulo unramified twist; the residue and valuation accounting uses total ramification. Therefore the arithmetic count at fixed \(T,u\) is bounded by
\begin{equation}\label{eq:calculation-193}
\fitmath{.86\linewidth}{(q_0-1)^2 q_0^{2h}.}
\end{equation}
\end{proof}

\begin{proposition}[The two-sided map at a fixed inducing pair]\label{calcs:F1.20}\label{calc:255ut}
For each fixed induced mark \(T\) of Lemma~\ref{calc:255uj} and \(2L<u<m\), Proposition~\ref{calc:255ur} gives a bijection of the marked classes. This includes independence of the choices in that construction with the pair of fields \(P,P'\) fixed. The change of ordinary field at the same mark is treated in Step~4 of the proof.
\end{proposition}
\begin{proof}
\proofstep{1}{Unramified translates}\hypertarget{proofstep:6402917}{}  The construction commutes with unramified twists. An unramified ground twist of uniformizer value \(v\) changes the relative label on the totally ramified quadratic \(E[g]\) by the unramified twist of the same value, by \eqref{calc:258a}, \eqref{calc:263a}, \eqref{calc:269b}, or the common ordinary integral. The principal prescription is unchanged. Both the marked root and the determinant have the corresponding powers, since \(4D+4i=2m+u\); these fix the valuation on the odd type. The companion decides the same extension by Proposition~\ref{calcs:F1.18}.

\proofstep{2}{Recovering the full ordinary quadratic}\hypertarget{proofstep:6403497}{}  Suppose two outputs agree, after absorbing any unramified twist. We use the same compact mark at \(\gamma\) by \eqref{calc:269b}. The two odd compact types corresponding to \(Y_P/\chi\) are identical. Thus in every odd tame tower of Proposition~\ref{calc:255un} their normalized low scalar quotients are identical. To verify this without assuming general tame base change for quartics, align the original two power bases as in Proposition~\ref{calcs:F1.14}: the polynomials agree to relative precision \(>D/2\) by conjugacy and their principal actions agree after transport. The same transport commutes with the odd lifts on all principal units by Galois invariance, equality to the degree power on embedded elements and the norm argument of Proposition~\ref{calcs:F1.14}. The low scalar quotient, which uses only that action and the common polynomial after alignment, therefore agrees. By Proposition~\ref{calc:255um} the two normalized relative answers over \(E\) coincide at every low inducing change in these towers.

Work in scaled heights. Fix such a change \(\beta\), and vary by lines \(\beta_0\) of heights \(\le R/2<L\). The corresponding quotient of ordinary test labels ranges over all characters of \(E^\times\) of heights \(\le R/2\). Indeed relative to the changed base the two Mackey differences have heights \(h(\beta_0),L\) for positive height, so the compact distance is \(h(\beta_0)\) by \eqref{calc:268b}. At height zero it is at most zero by the same conductor calculation or the tame and unramified changes. The map is injective since conjugation would add a change of height \(L\). On fixing the character value on a ground uniformizer, both sides have \(2(q_{\rm res}-1)q_{\rm res}^{\lfloor R/2\rfloor}\) choices by the valuation index and the determinant. This proves surjectivity without a linearity assertion.

Keep \(X\) fixed in the ordinary formula for the relative twist, which is possible since the added compact character is trivial above \(R/2\). Variation gives
\begin{equation}\label{eq:calculation-194}
\fitmath{.86\linewidth}{\frac{n-pX+X^2}{\widetilde n-\widetilde pX+X^2}
                                     \in U_E^{>R/2}.}
\end{equation}
Indeed the arguments include the same \(\gamma^2\); the labels varied here are the compact changes. At zero this recovers \(n\) to relative precision \(>R/2\). At \(v_Pz=-\lfloor D\rfloor\), for a sufficiently large scaling, \(X\) has height \(2\lfloor D\rfloor-L\), less than \(R\) by at most \(3/2\). Subtracting the two norm comparisons gives the \(p\) bound to within \(3/2\) grades. Descend by the arbitrarily large odd scaling: in original units the endpoint \(-R/2\) is nonintegral, so \(v_E(p-\widetilde p)>-R/2\). The ordinary quadratic types can thus be read at exactly the same \(g\) by the companion argument. Changing to this common presentation also commutes with the norm rule on principal actions. Put \(\Delta\Lambda\) equal to their field-label quotient on \(J=E[g]\). It kills increments of \(E\)-order \(>R/2\). The low quotients imply that it kills every \(1-X/g\) from Lemma~\ref{calcs:F1.10} on every odd tame lift, using norm lifts of \(\Delta\Lambda\).

\proofstep{3}{Separation on the last unit grade}\hypertarget{proofstep:6406753}{}
We give a unit calculation which also applies above the scalar
Swan. First record the common endpoint count. Put \(q_0=|k_F|\)
and \(a=(m+1)/2\). At a prescribed value of the test determinant
on a ground uniformizer the ball of distance at most \(L\)
from \(T\) consists exactly of the two inducing families from
\(P,P'\) through height \(L\). Indeed both are in the ball by
the two Mackey calculations of \eqref{calc:306a}. Changing either
inducing line through height \(L\) leaves its conjugate ratio
of height \(L\), since conjugation gains \(i\) on unit increments.
Thus conjugation acts freely within each family. The families
are disjoint since their intersection would have an unramified
quadratic self-twist at odd Swan. Each gives
\((q_0-1)q_0^L\) classes, the valuation index two cancelling
the conjugation orbit size. This exhausts the compact upper
bound. For \(L<a\) there is one ordinary group and the label
can vary through height \(L\). For \(L\ge a\) the affine
displacements run from order \(m-L\) modulo order \(a\)
by the rank-two calculation of Lemma~\ref{calc:255q}.
This gives at most \(q_0^{L+1-a}\) polynomials with at most
\(2(q_0-1)q_0^{a-1}\) labels each. This count uses only the
rank-two comparison. Below distance \(L\) only the first
field is needed, by the count of Step~2 with any cutoff
less than \(L\) and \(a\).

Write \(\zeta=\Delta\Lambda\). If it is nontrivial on principal
units denote its last nontrivial grade in this step by \(h\), so \(0<h<R\).
Set \(B_0=u-2L>0\). For \(h=B_0\) we have \(R/2<L<a\)
in the present range. The endpoint count and the individual
signs on both fields allow every change of the compact label
through height \(L\). Its ordinary coefficient \(X\) at
\(\psi_E^\circ\) on orders \(>R/2\) can have any leading
digit at order \(-L\). Indeed \(d=\lfloor R/2\rfloor+1\)
satisfies \(d\le L<2d\), so any such ordinary character on
\(U_E^d/U_E^{L+1}\) extends to the whole label with prescribed
value on the ground uniformizer.
The normalized formula \eqref{calc:263a} gives
\(\zeta(1-X/g)=1\) for all these choices, contradicting the
last grade \(u-2L\).

For \(h\ne B_0\) take odd tame Galois scalings as in Step~2
with \(u\equiv3\bmod4\) in scaled letters. For example take
ramification \(7^\ell\) and residue degree \(3\cdot7^\ell\)
with the required parity of \(\ell\), since \(2^3\equiv1\bmod7\).
The norm lift scales \(h\) exactly by the residue trace on
the leading grade. The gaps \(|h-B_0|\) and \(R-h\) now
increase without bound. Put \(x_w=X_w/g\) for the ordinary
coefficient of the compact test change at a low inducing
centre \(w\). Vary this centre by an inducing character of
height \(p<D,\ p\ne L\). Its distance \(s\) from the centre is
\(p\) if \(p<L\) and \(2p-L\) if \(p>L\). Indeed the
conjugate ratio at the centre still has height \(L\) since
\(D-i<L\). For \(s>R/2\) ordinary duality and \eqref{calc:268b}
therefore give
\[
 v_J(\Delta x)=u-2s,\qquad \Delta x=x_{w'}-x_w,\qquad
 \zeta\left(1-\frac{\Delta x}{1-x_w}\right)=1 .
\]
The leading digit of \(\Delta x\) is arbitrary. Distinct
inducing digits have pairwise distance \(s\), so their
compact differences have distinct leading digits, counting
also the unchanged test. In particular \(s=(u-1)/2\)
gives centres with \(x_w\) of grade one and arbitrary digit.

Here are the precision properties needed for separation.
All nonzero differences of numerators have odd grade, since
they lie in \(E/g\). Moreover if \(s>L\) with increasing gap,
the numerators at distance \(s\) are multiples of a single
element of grade \(u-2s\) by ground residue lifts, modulo
four additional grades. Indeed write
\(\Delta X=A+C(z-\Tr_{E/F}z)\) with \(A,C\in F\), where
\(z=\varpi^a\gamma\) is the uniformizer of the compact mark
and \(f\) its minimal polynomial. On ground increments the normalized pairing
with \(\Delta X\) has coefficient \(A\), since
\(\Tr_{E/F}(z\Delta X/f'(z))=A\).
The central character of the change is the restriction of
the height-\(p\) inducing character. Hence it is trivial on
increments of doubled ground order above \(\max(p,R/2)\),
and \(v_E A\ge-\max(p,R/2)\). Here
\(s-p=(s-L)/2\) and in the applications \(s-R/2\)
also tends to infinity. The remaining ground coefficient
\(C\) has a single digit modulo a gain of four in \(J\).
This argument applies to the centres too.

If \(h>B_0\), take the largest odd \(t\le h\). Then
\(s=(u-t)/2\) lies strictly between \(R/2\) and \(L\).
For \(t=h\) the leading digit gives the contradiction.
For \(t=h-1\) compare two centres with distinct first digits
and the same chosen leading numerator digit. The numerator
difference has grade at least \(t+2\) by odd parity. Dividing
the two tested units gives at grade \(t+1\) the product,
up to sign, of the numerator digit and the difference of
the centre digits. This again gives the full grade.

If \(h<B_0\), take the largest \(t\le h\) congruent to
\(u-2\bmod4\). Then \(s=(u-t)/2>L\) is odd,
\(p=(s+L)/2<D\), and \(l=h-t\le3\).
Take four centres with distinct first digits \(c_j\).
Through grade \(h\) the four fractions are of the form
\(a_j V/(1-c_j U)\), using residue lifts, with
\(v_J V=t,\ v_J U=1\). Choose the numerator digits \(a_j\)
so that the moments \(\sum_j a_j c_j^n\) vanish for
\(0\le n<l\) and are arbitrary at \(n=l\). The Vandermonde
matrix is invertible. In multiplying the four tested units,
the lower moments gain at least four grades, and products
of two numerators disappear since \(2t>h\) after scaling.
The digit in direction \(VU^l\) is arbitrary. This last
contradiction proves triviality on principal units.

The ground determinant fixes the residue action by \eqref{calc:258a}. The marked root fixes the quotient at \(\gamma g\), of odd valuation \(-2m-u\), while the ground uniformizer has valuation four and its value is fixed by the determinant. These fix the full label. This proves injection by \eqref{calc:269b}.

\proofstep{4}{Surjectivity by the compact class count}\hypertarget{proofstep:6409384}{}  In \eqref{calc:269b} the odd quadratic monic at height \(R\) has \((q_0-1)q_0^h\) choices through relative precision \(R/2\), by counting the norm and trace digits; at each monic the labels have \((q_0-1)q_0^h\) choices modulo unramified twist. Distinct ordinary monics are exactly distinguished by this precision, by conjugacy and the companion column, and the label is then the full character on the common inducing group. Thus the compact count is exactly \eqref{eq:calculation-193}. Injection, unramified covariance and the arithmetic upper bound give surjectivity, including the full unramified families. The comparison is independent of the choices at fixed mark: if the same compact input gave two arithmetic outputs, their restrictions on \(P\) would have the same central and all scalar factors by Proposition~\ref{calc:255uo}, Proposition~\ref{calc:255uq}. Over residue cardinality at least four use Proposition~\ref{calc:255bm}. In residue cardinality two use Proposition~\ref{calcs:F1.18} over \(F_2\), then Proposition~\ref{calcs:D6.2} and the two extension signs as in that proof. We give the transport of the lifted relative prescription
explicitly. Fix first the same mark, in two ordinary fields
\(E,E'\). By the companion calculation in the proof of
\eqref{calc:269b} the affine identification \(I:E\to E'\)
takes \(\gamma\) to \(\gamma'\), preserves valuation and respects
products to relative order \(a=(m+1)/2\). It preserves the
normalized additive character on orders \(>-a\), by taking
the coefficient of \(z\) in \(zx\) there. Label changes of
height \(<R=u/2\) correspond under \(I\), since the ordinary
matrix correction cancels in the quotient.

Write the relative quadratic over \(E\) at its coefficient
\(g\) with field label \(\Lambda\). Transport the trace and
norm of \(g\) by \(I\) and let \(g'\) be a root of the
resulting monic. Its Newton slope still has denominator two.
The induced map \(I_2\) on the bases \(1,g\) and \(1,g'\)
respects products to relative order \(2a\) in quadratic
grades. Indeed each product is reduced by that same monic
rule, with errors gaining \(a\) in base orders, and the
opposite parities prevent loss when measuring either input.
Thus \(\Lambda\circ I_2^{-1}\) is a character, since
\(2a>u\). It obeys the ordinary prescription. In fact traces
of corresponding products agree under \(I\) to the same
relative precision measured from the product, and the trace
arguments on the ordinary subgroup have order \(\ge-R>-a\).

This gives the required relative representation over \(E'\).
Its centre is the transported one by \eqref{calc:258a} on
ground scalars and on \(\gamma+C\). The untwisted standard
and all scalar standards at heights \(<R\) transfer by the
ordinary formula and \eqref{calc:287c}. Indeed the scalar
midpoint transfers by the same additive precision, the
coefficient plus that midpoint still has order \(-R\), and
the norm argument agrees to relative order \(a>R\).
Hence \eqref{calc:263a} and Proposition~\ref{calcs:E2.8} identify this
presentation with the relative input for the same compact
class.

Under unramified extension these two basis maps extend by
scalars. Products of conjugates still correspond to relative
order \(2a>u\) for \(I_2\) and \(a>R\) for the test changes
under \(I\). The normed labels therefore correspond, including
the common unramified sign on the relative coefficient field.
The two lifts of the mark correspond by the full ordinary
alignment in Proposition~\ref{calcs:F1.14}. If the mark
changes as well, first twist the relative input as in
Proposition~\ref{calcs:F1.18}. The change of test label
lifts by norm. This proves that both lifted presentations
give the same compact class over \(F_2\), and the companion
fixes the remaining extension.
\end{proof}

\begin{lemma}[Regular test variation across ordinary fields]\label{calcs:F1.21}\label{calc:255uu}
Assume \(m\le u<2m\) and \(2(m-2i)<u\), with an induced minimizing test in the presentation below. The quadratic test response admits regular ordinary digits through changes of the ordinary coefficient field, including the zero of an inducing perturbation. The normalization and digit extraction use the ordinary companion identification and the individual quadratic standard formulas; they do not require the ordinary field to stay fixed.
\end{lemma}
\begin{proof}
We now consider the nonsplit case \(m\le u<2m\) with an induced minimizing test. We use
\begin{equation*}
\fitmath{.987\linewidth}{m\le u<2m,\quad 2L<u,\qquad
 L=m-2i\ge i,\quad A=m-i,\quad R=u/2,\quad D=(R+L)/2,\quad
 b=D-L,\quad a=(m+1)/2,\quad d=m/2 .}
\end{equation*}
Thus \(D=A-\delta/4<A,\ R<m,\ b<i,\ D/2<L\). The letters \(B,s,H\) are as in Lemma~\ref{calc:255uj}; here \(B\) is the raw coefficient, not the affine polynomial of \eqref{calc:254a}. We use \(z_E=\varpi^a\gamma,\ f=f_{z_E}\). The following calculation does not assume that the quadratic field of \(\gamma\) stays fixed. It gives regular digits also at the zero of an inducing perturbation.

\proofstep{1}{Trace phases on a cofinite set}\hypertarget{proofstep:6413007}{}  Use Lemma~\ref{lem:bounded-diff}(2) on each
coordinate with the others fixed. Write \(2^N\) for the field
size and clear inverse Frobenius powers by a common change of
variables. For \(C\) exceptions and at most \(M\) monomials,
\(2^N-1>C(1+NM)\) suffices for the gap of \(C\) frequencies.
For coefficient separation use the orbit calculation in the
proof of part~(3) in all variables at once. If the absolute
exponents are bounded by \(D_0\), take also
\[
 2^N-1>D_0(1+2^{\lfloor N/2\rfloor}).
\]
Then every coincidence after the shorter doubling shift is
an integer equality. The collected vectors with an odd coordinate
have disjoint orbits of length \(N\), and Fourier inversion on
the torus divides only by an odd number. This part works in
a single field with its own Witt coefficients.

Thus for a binary phase of denominator \(2^b\), \(b\ge1\),
twice the exponent gives \(2B_\beta=0\bmod 2^b\) for each
collected nonconstant coefficient. Its top digit alone gives
the corresponding binary trace term. Collection uses trace
Frobenius and remains valid at allowed zero coordinates. For
descent we use part~(3) only with coefficients defined over the
base and with the constant fixed.

\proofstep{2}{Regular extension of principal characters}\hypertarget{proofstep:6416282}{}
We give the extension argument also for the varying ordinary
fields used below. A polynomial trace phase is the exponential
of an absolute unramified trace of a polynomial in
Teichm\"uller digits with bounded dyadic denominators. We allow
inverse Frobenius, and Laurent powers of coordinates restricted
to the multiplicative group. Throughout this argument the
number of grades is fixed.

Take a principal character given by such a phase on
\(U^j/U^{h+1}\), with any free parameters. It extends to
\(U^1/U^{h+1}\) by a phase of the same kind. This includes a
prescribed ordinary law on \(U^j\) when \(2j>h\). The assertion
holds for one formula over all unramified extensions, and also
in a single sufficiently large residue field with coefficients
in that field. In the latter assertion the bounds depend only on
the initial precision, degrees and number of grades.

We need only that multiplication, inversion and the digit
sections of the principal groups are regular at the chosen
precision. For an Eisenstein algebra with regular coefficients
this follows by reduction in the power basis of its uniformizer
\(z\). Write the constant term of the monic as \(\pi u\),
where \(\pi\) is the ground uniformizer and the leading digit of
\(u\) is invertible in the parameter ring. After subtracting
each digit, divide the remainder by \(z\) using the monic.
This requires dividing the constant coordinate by \(\pi\)
and then by \(u\). The first operation just shifts digits of
a divisible coefficient. Principal inverses use a finite geometric
series. These operations have bounded degree at fixed precision,
also when the different changes.

To extend by one grade \(l=j-1\), set \(s(x)=1+[x]z^l\).
The given character evaluated on \(s(x)s(y)/s(x+y)\) is a
symmetric normalized cocycle \(C(x,y)\) on the additive residue
group. We seek section values \(b(x)\) with
\(b(x)b(y)/b(x+y)=C(x,y)\). All group variables range over
the full residue field. The other digits are parameters.

First suppose \(C\) has order at most two. It has a binary
trace expression by step~(1), applied to twice the exponent.
In that expression replace the exponent \(P(x,y)\) by
\(P(x,y)-P(x,0)-P(0,y)+P(0,0)\). Normalization preserves
the phase and only mixed terms remain. In the binary exponent
move each positive total group degree \(2^a n\), \(n\) odd,
to degree \(n\) by trace Frobenius, including the coefficients
in this operation. Clear fractional exponents by one common
Frobenius power. The resulting distinct group degrees belong to
distinct doubling orbits. Substitution of sums of group variables
preserves homogeneity. Thus symmetry and the cocycle identity
hold as polynomial identities in each degree. Indeed no two
distinct monomials of the resulting degrees, including their
parameter exponents, are related by doubling. The orbit argument
of Lemma~\ref{lem:bounded-diff} separates them on the torus,
already in one sufficiently large field. With fixed base
coefficients the identities hold over that base as well.

For a homogeneous symmetric cocycle \(B(x,y)\) of degree \(n\)
let \(c\) be the coefficient of \(x^{n-1}y\). Differentiating
the cocycle identity in its third variable at zero gives
\[
 \partial_y B=c\big((x+y)^{n-1}-y^{n-1}\big).
\]
For odd \(n\) subtract the coboundary of \(cx^n\). Both
derivatives now vanish, so the odd-degree remainder is zero.
For even \(n>2\), the coefficient of \(x^{n-2}y\) in a
\(y\)-derivative is zero, whence \(c=0\). Both exponents are
then even in every surviving term. Take a square root and
repeat, using trace invariance. At \(n=2\) the term \(cxy\)
has primitive with additive exponent
\(\Tr([c^{1/2}x])/4\), since
\[
 [x]+[y]-[x+y]\equiv 2[(xy)^{1/2}]\pmod4 .
\]
This also gives regular dependence on all the parameters.

If \(C\) has order dividing \(2^B\), \(B>1\), solve first
for \(C^{2^{B-1}}\). Divide the chosen trace expression for
the primitive by \(2^{B-1}\) before reduction modulo integers.
Its denominator now divides \(2^{B+1}\), since the binary
calculation used at most a fourth root of unity. Removing the
coboundary of this lift leaves a cocycle of order dividing
\(2^{B-1}\).
Thus the order of the residual cocycle decreases, even when
the cochain has larger order. The number of operations and all
new supports are bounded in terms of the original data.
The same proof in one field uses only finitely many bounds
from step~(1).

The remaining choices at grade \(l\) are precisely multiplication
of \(b(x)\) by \((-1)^{\Tr(tx)}\) for a free residue digit \(t\).
Taking one such digit at each step gives all extensions, jointly
in the free variables. In particular one can retain any specified
extension at a special parameter by matching these digits
successively, including the trivial extension at the origin
when available. Residue and uniformizer values can be specified
separately.

One can likewise match a regular family of extensions along
a coordinate slice, for instance \(h=0\) with \(s\) still free.
At each new grade, after matching the deeper grades, the ratio
of the prescribed to the constructed section values on the
slice is \((-1)^{\Tr(t(s)x)}\). In its additive exponent modulo
\(2^b\), \(b\ge1\), the Fourier coefficient of \([x]\) on the
residue torus is \(2^{b-1}[t(s)]\). By step~(1) this coefficient
uses only bounded Frobenius shifts of the given coefficients
in \(s\), since only the doubling orbit of the linear term
contributes. Its top digit gives a regular \(t(s)\), which
we use independently of \(h\). For a uniform family over all
extensions the same matching holds in small fields by
Lemma~\ref{lem:bounded-diff}(3), since the character ratio
is normalized at \(x=0\).

\proofstep{3}{Unramified compatibility of the character extension}\hypertarget{proofstep:6419736}{}  For a fixed character use Lemma~\ref{lem:finite-log}.
The logarithm is taken in the truncated polynomial ring before
evaluation. Applied to the product of the conjugate polynomials
it gives the trace formula for every unramified degree.

There is a useful automatic compatibility for these constructions. Fix the base digits and a principal-unit quotient \(U^j/U^{h+1}\) in a fixed field. Suppose a single polynomial trace expression with coefficients over this base gives characters on this quotient in every finite unramified extension. Then these characters are exactly the norm lifts of the base character, including in even degrees. Indeed divide by those norm lifts, available by the preceding formal-log calculation. The quotient is one on the base. On the last grade \(1+[x]\pi^h\) it is an additive residue character. By the coefficient argument above only the orbit of \(x\) survives, with a unique coefficient in the base residue field. To see that this holds even in small extensions, collect the powers by Frobenius before restricting to any residue field. The finitely many other coefficients vanish modulo the fixed denominator by the large extensions, hence identically in the base Witt ring at that precision. The constant phase is one at zero. Nondegeneracy of the base trace now makes the remaining coefficient zero. Descend one grade using the digit section with last digit zero. This is again a uniform polynomial trace expression. Induction proves the assertion. It applies also over any field of definition of the fixed digits. It proves no assertion about a uniformizer or residue character, nor about a ramified base change. In particular no cancellation of an even degree in a sign is involved.

\proofstep{4}{Regularity of the test family}\hypertarget{proofstep:6422436}{}  Let \(h<A\) be an integral height bound and \(w\) of order \(\ge-h\) in \(P\). We use \(\beta\) ordinary at \(w\) for \(\psi_P^\circ\) on grades \(>h/2\), with the preceding extension. Take
\(T_w=\Ind_{P/F}(\chi\beta).\)
The ordinary polynomial of \(T_w\), its label on principal units and its value at its coefficient relative to the original value can be taken regular in the preceding sense. For the characteristic polynomial first take the raw midpoint \(B_w=B+sw\) of \(\chi\beta\), ordinary on the original upper half. We use \(N B_w,\Tr B_w+p_\kappa\) as the norm and trace of a compact representative, with \(p_\kappa\) a fixed ordinary coefficient of \(\kappa\). This gives the true ordinary class through relative weight \(>d\) by \eqref{calc:103c}, \eqref{calc:296b} applied to this induction: the norm bound is \(2(\lfloor m/4\rfloor+1)>d\) and the trace error has relative weight \(\ge m-2\lfloor m/4\rfloor>d\). One can retain the original coefficients at zero by adding the original higher errors. The ordinary groups are identified by their companion matrices.

Write \(\gamma_w,\chi_w\) for this representative and its true label. For \(C\) of ground height at most \(d\), choose a scalar \(\mu\) with this coefficient above \(d/2\), as in the extension fact. We use \(p_C=B+C+a_C\) of \eqref{eq:calculation-162} on the fixed lattice of orders \(>A/2\). Both norm increments there reach the ordinary range of \(\mu\), and \(p_C\) has fixed leading digit. The comparison of the two quadratic standards gives
\begin{equation}\label{eq:calculation-195}
\fitmath{.86\linewidth}{\frac{\chi_w(\gamma_w+C)}{\chi_E(\gamma+C)}
   =\beta(p_C+sw)\,(\chi\mu_P)(1+sw/p_C)\,
       \psi_P(-sw)\,\psi_F(\Tr(\gamma_w-\gamma))\,
       \mu\!\left(\frac{N(\gamma+C)}{N(\gamma_w+C)}\right).}
\end{equation}
This uses \eqref{eq:calculation-151} with the true higher line \(\chi\mu_P\), valid since \(h<A\) and the change is ordinary on the middle shell. The norm adjoint here is polynomial as in Proposition~\ref{calc:255um}. All ratios have fixed leading digits; variable lines can have value 1 on the residue lifts and uniformizer. Principal units are ground units times \((\gamma_w+C)/\gamma_w\) in these coordinates, with \(C\) in the indicated ball, using the basis \(1,1/\gamma_w\). The ground action is known by determinants. This proves regularity on all needed arguments, even when \(A-h\) is smaller than the ordinary threshold of \(\beta\).

\proofstep{5}{Normalizing the additional digits}\hypertarget{proofstep:6424958}{}  For any such ordinary field use the normalized value
\begin{equation*}
\fitmath{.987\linewidth}{\mathcal{Q}_w(x)=\chi_w(1+x_w)\psi_F(-\Tr(\gamma_w x_w)),
       \qquad x_w=x_0+x_1 z_w,\qquad z_w=\varpi^a\gamma_w ,}
\end{equation*}
where \(x=x_0+x_1 z_E\). If the normalized polynomial differs from \(f\) by \(\varpi Q\) of \(v_E Q(z_E)\ge v>0\), one can impose
\begin{equation}\label{eq:calculation-196}
\fitmath{.86\linewidth}{\mathcal{Q}_w(x)=\mathcal{Q}_0(x)
                         \quad(v_E x\ge r)}
\end{equation}
for \(r\le a,\ 2r+v>m,\ 2r\ge a\), using the ordinary freedom in the polynomial, provided \(v\le a\). Indeed the polar under addition is \(\psi_F(-\Tr(\gamma_w x_w y_w/(1+x_w+y_w)))\), since \(2r\ge a\). It agrees with the original one by the relative affine product and trace precision \(v\), exactly as in Proposition~\ref{calc:255ta}. The quotient is additive and trivial on grade \(a\). A change of normalized companion on the last column of relative grade \(\ge a\) preserves the test. On the normalized law its effect is the inverse trace pairing of the coefficient change with the original multiplication matrix of \(x_w\): the change of this multiplication matrix itself cancels by the ordinary law. In the notation of \eqref{calc:254b}, the change by \(Q_*H_*\), \(H_*=\varpi e_{12}\), gives \(\psi^\circ_w(-Q_* x_w/(\varpi^{a-1}z_w))\). As \(v(Q_*)\ge a\), these supply all additive characters trivial on grade \(a\), with ambiguity \(v(Q_*)\ge m+1-r\). This proves \eqref{eq:calculation-196}. If the data vary, the needed digits are regular by additive trace duality on basis directions: collect the Frobenius powers of each variable term as in \eqref{eq:calculation-152}; terms outside the orbit of one vanish by additivity and orthogonality. One may choose the extra change zero at the original test. Thus \eqref{eq:calculation-196} does not impose any discontinuous choice of field or of a sign. A change satisfying the stronger equality at a smaller grade may of course be retained.

\proofstep{6}{Tate ratios and digit normalization}\hypertarget{proofstep:6427061}{} We verify the bounds used in \eqref{eq:calculation-195} and \eqref{eq:calculation-196}.  On \(v_P y>A/2\) the ground trace has order \(>A/4+i/2>d/2\), and the norm has order \(>A/2>d/2\) since \(i\le m/3\). At a possible middle grade \(A/2\) the same two strict ground inequalities hold. The shift by \(sw\) has relative order at least \(A-h>0\), and the lower character is linear at that middle grade since \(h<A\). Thus in the ratio of Tate sums the higher character is retained at \(1+sw/p_C\), while the linear contribution of the lower one cancels the translated additive term. Inverting this arithmetic ratio and including the compact trace and norm changes gives exactly \eqref{eq:calculation-195}. The residue and valuation factors in this check use the fixed leading term and the chosen value on a uniformizer. At the normalization step, taking the quotient of the two polar formulas gives one since \(2r+v>m\). The remaining linear character is trivial at grade \(a\); the displayed pairing has denominator of intrinsic grade \(2a-1=m\) for the conductor-one character. Parameters of grade at least \(a\) therefore give the full dual of the interval of grades \([r,a)\), with annihilator at \(m+1-r\). This checks the free-digit extraction, conditional on the ordinary companion identification and the individual rank-two standard formulas.
\end{proof}

\subsection{The ordinary quartic and its principal character}

\begin{proposition}[An ordinary quartic above the scalar Swan]\label{calcs:F1.22}\label{calc:255uw}
Keep Lemma~\ref{calc:255uu} with \(D=(R+L)/2\). Take one compact input at the induced mark, using Proposition~\ref{calc:255ta} to present it with the recursive label \(\chi_E\). There is a monic \(M\) of degree four over \(P\), unique through relative weight \(D/2\) at \(-D\), with roots of valuation \(-D\), satisfying the following comparison in all the odd tame towers of Proposition~\ref{calc:255tb}. For any inducing change \(\beta_1\) on \(P\) of height \(\le D\) with ordinary coefficient \(w\) at \(\psi_P^\circ\) above \(D/2\), the signed compact value at the dual of \(\Ind(\chi\beta_1)\), under a further change \(\beta_0\) of height \(\le D/2\), varies by exactly
\begin{equation}\label{eq:calculation-197}
\fitmath{.86\linewidth}{\beta_0(s^4 M(w)).}
\end{equation}
Heights in this assertion scale with the base. As \(4D=2L+u\) is odd this is a genuine odd quartic coefficient over \(P\). There is no large conductor or different requirement. We need only four low probes to construct it.
\end{proposition}
\begin{proof}
\proofstep{1}{The actual shallow argument}\hypertarget{proofstep:6429566}{}  We use \(T_w,\gamma_w,\chi_w\) as above, normalized on grades \(>R/2\) as in Proposition~\ref{calcs:F5.1}. This is possible by Lemma~\ref{calcs:F1.21}, since for \(v\ge\nu+1\) the least such grade \(d_0=\lfloor R/2\rfloor+1\) satisfies \(2d_0+v>m,\ 2d_0\ge a\). In the common group one starts with that polynomial and uses the normalized correction. The changed test by \(\beta_0\) is in the same ordinary group as \(T_w\) by Mackey since \(D/2<L\), and its quotient label has the height of \(\beta_0\) for positive height. In particular it is trivial above \(R/2\). For the shallow quotient label on the whole field use \eqref{eq:calculation-165} at \(B_w=B+sw\). That calculation needs only that \(\beta_0\) be trivial above \(D/2<A/2\): in the high Tate quotient at \(B_w+C+a_C\) the shell is unchanged. The normalized scale of the original \(\beta_1\) need not be the normalized scale of the new mark. Thus the low evaluation at \(\gamma_w+C\) is \(\beta_0(B_w+C+a_C)\). Denote the resulting argument map by \(\mathcal{W}_w\). By \eqref{calc:262a} the actual variation is evaluation at
\begin{equation}\label{eq:calculation-198}
\fitmath{.86\linewidth}{s^4 B(w)=\mathcal{W}_w\big(f_\beta(\gamma_w)\big)
                                      \pmod {U_P^{>D/2}},}
\end{equation}
where \(\beta\) without subscript denotes the compact quartic coefficient. The argument before applying \(\mathcal{W}_w\) has odd order \(-2m-u\) by \eqref{calc:254a} at this maximizing polynomial. Consequently \(B(w)\) has order \(-4D\), with fixed leading digit independent of \(w\). Indeed the term \(-{\sf A}\) is uniquely leading at each such evaluation and the shallow map preserves the affine leading digit. Equation \eqref{eq:calculation-198} is intrinsic since the varying characters detect the whole class.

These classes on embedded arguments extend by inclusion through the scaled precision in the odd towers. One verification is to use the embedded true mark and its label over the larger field. The normalized agreement above \(R/2\) lifts: in the norm of a principal increment the linear term is the trace, the products of two or more increments commute with affine transfer with gain at least the scaled \(\nu+1\); paired against \(\gamma\) the error is killed by \(2d_0+\nu+1>m\) in the new grades. The trace increment rounds into the original domain, and the higher norm terms in the normalized quotient cancel by the same polar calculation as in \eqref{eq:calculation-313}. Equivalently, one can transport the prescription by Lemma~\ref{calcs:F5.3}. The value \(f_\beta(\gamma_w)\) is embedded. Its affine ratio has ground height \(<m/2\) since the argument is odd. The adjoint \(a_C\) lifts on the scaled lattice above \(A/2\) by trace as in Proposition~\ref{calc:255um}; the cross trace after multiplication by \(C\) has positive order by \(A+i=m\) and the strict lower bound on that lattice. This proves the claim also on the residue digit and valuation.

\proofstep{2}{Four probes and descent}\hypertarget{proofstep:6432568}{}  Scale to Lemma~\ref{calc:255uv} with \(D=k-1/4\), and vary \({\sf B}\) by adding \([t]\) times an element of order \(\nu\), leaving \({\sf A}\) fixed. For \(t\ne0\) use the two split sources of Lemma~\ref{calcs:E2.10}. Write \(Z_j=(T_j)|_{W_P}/\chi\) as in Lemma~\ref{calc:255ul}. Their depths are \(k,k-1/2\) by \eqref{eq:calculation-89} and the same Swan and conjugation argument as there. Denote their product monic by \(M_*\), with any true coefficients including scalar shifts. For probes of height \(\le k-3\) and changes \(\beta_0\) of height \(\le(k-3)/2\), \eqref{eq:calculation-89} gives exactly the shallow argument \eqref{eq:calculation-198} with the moving quartic. Indeed the test character is changed only below the middle grades, and the two monic evaluations multiply. The polynomial of the probe can be taken of relative displacement order \(\ge\nu+2\) with normalized agreement from grade \(r\) in Lemma~\ref{calcs:E2.10}: the extra three grades give \(2(k-3)-L=S_1-6\), sufficient also at \(u=m\). On the arithmetic side apply the scalar shell quotient on the true \(Z_j\), with a probe coefficient ordinary above \((k-3)/2\). We obtain
\begin{equation}\label{eq:calculation-199}
\fitmath{.86\linewidth}{B_t(w)\equiv M_*(w)
                                  \pmod {U_P^{>(k-3)/2}} .}
\end{equation}
Here \(B_t(w)\) is \eqref{eq:calculation-198} with the moving polynomial. It is regular in perfected digits for fixed probes: the argument is still of the fixed odd order, and the adjoint is on the fixed lattice above \(A/2\), with division only by fixed leading digits. At zero this is the genuine \eqref{eq:calculation-198}.

Take four probes of height \(k-3\) with distinct nonzero leading residues after an odd unramified enlargement, with any chosen inducing lines ordinary there. Interpolate \(B_t(w)-w^4\) by a cubic and restore the monic term, obtaining \(M_t\). To the precision in \eqref{eq:calculation-199} take regular digit representatives. At nonzero \(t\), \(M_t-M_*\) has relative coefficient weights \(>D/2-15\): the normalized Vandermonde is invertible and the loss beyond rounding is at most \(3(D-k+3)\). The interpolation works at \emph{every} probe of height \(\le k-3\) to the evaluation precision of \eqref{eq:calculation-199}, by integrality of interpolation on that ball. The congruence, and the Newton bounds at weight \(-k\) from the two true factors, pass to zero by polynomial digits on arbitrarily large residue fields. In this assertion one may also test any inducing change of height \(\le k-3\) with the specified ordinary coefficient, since the four interpolation probes are independent of that change. For a fixed additional probe one uses its own true fixed data and varies only \(t\). In particular the zero polynomial \(M_{t=0}\) has constant of order exactly \(-4D\) and the other coefficients satisfy the bounds for roots of height \(\le k\).

In the scaled Galois tower the monic at zero is invariant through relative weight \(D/2-15\), by uniqueness on the four probes and covariance of \eqref{eq:calculation-198}. Average over the odd group. Dividing the weights back by a sufficiently large ramification degree, the nonconstant lower coefficients have strict Newton inequalities at \(-D\) in the original field: their possible weights are separated from zero by at least a quarter grade. The recovered coefficients through \(D/2\) are unique since the relative coefficient lattices have step one and this cutoff is a nonintegral odd eighth modulo quarter grades. More explicitly, in a common larger tower compare two recovered monics on the four embedded probes from the smaller tower, using \eqref{eq:calculation-198}. If necessary take yet larger scaling so the additional evaluation losses there are strictly smaller than the loss allowed in the smaller tower. The same Vandermonde gives agreement through \(D/2-O(1/r_{\rm small})\) in ground units, hence through \(D/2\). Any prescribed ground or tame probe can be included after sufficiently large further scaling: its positive gap below \(D\) increases without bound. The same is true of the gap in the height of a shallow variation below \(D/2\). The class comparison on embedded arguments therefore proves \eqref{eq:calculation-197} with strict precision, since an error at or below the claimed cutoff would be detected after scaling. In using the probe proof for an originally prescribed coefficient ordinary only above \(D/2\), use the bound \(\lfloor D\rfloor\) before scaling, which gives the same ordinary cutoff. This proves the polynomial assertion and uniqueness. At this stage the loss of boundedly many digits at the moving split polynomial is allowed; it is not a claim of an exact crossing at that polynomial.
\end{proof}

\begin{proposition}[The principal character and the absolute marked tests]\label{calcs:F1.23}\label{calc:255ux}
We apply Proposition~\ref{calc:255uw}, \(K=P[G]\) with monic \(M\), and \(g_w=g_{\gamma_w}\), the monic of the unscaled coefficient. Put \(g=g_0,\ \lambda_D\) for the compact quartic label as in \eqref{calc:262a}. For all the changes of Proposition~\ref{calcs:F1.22} there is an actual ordinary character \(\lambda\) on \(U_K^1\) at \(G\), satisfying
\begin{equation}\label{eq:calculation-200}
\fitmath{.86\linewidth}{{\displaystyle
 \frac{\psi_P^\circ(-4w)\beta_1(s^4M(w))}{\lambda(1-w/G)}
  =\frac{\psi_F(-4\Tr(\gamma_w-\gamma))\,
                  \chi_w(f_\beta(\gamma_w))}
     {\chi_E(f_\beta(\gamma))\,\lambda_D(g_w(\beta)/g(\beta))}.}}
\end{equation}
It is canonical on requiring this also in the odd tame towers. It satisfies
\begin{equation}\label{eq:calculation-201}
\fitmath{.86\linewidth}{\lambda(q)=\chi(q)^{-4}\omega_\Pi(N_{P/F}q)
                                        \qquad(q\in U_P^1).}
\end{equation}
Take this prescription also on residue units, and choose the remaining valuation action to make the raw \(w_P(Z)\) equal \eqref{calc:262a}, with \(Z\) the odd parameter of Proposition~\ref{calcs:D6.1}. Then \(Z^\sigma=Z\eta,\ \eta=\chi/\chi^\sigma\), and both extensions of \eqref{calc:253c} give all the absolute marked comparisons on this inducing field. This assertion still allows an unramified determinant discrepancy on \(P\).
\end{proposition}
\begin{proof}
\proofstep{1}{Testing low-factor relations with ordinary units}\hypertarget{proofstep:6438890}{}  We use any signed product of the factors in \eqref{eq:calculation-200}, including a fixed \(q\) in the argument of \(\lambda\) if desired. In this case put \(N_{P/F}q\) into the argument of \(\lambda_D\) and multiply the right numerator by \(\chi(q)^4\). Test every relation with the ordinary group, so that at \(G\) the total argument differs from 1 by order \(>D/2\). We must get the indicated ordinary trace as value. By Proposition~\ref{calcs:F1.22} the quotient is independent of the shallow part of each inducing line, so for all new variables choose the regular extension Lemma~\ref{calc:255uu}. In particular we can do so for fixed inputs at the specialization, using first Proposition~\ref{calc:255tb} and the odd power rule for embedded data. For the right side the rule follows directly by lifting the normalized test and evaluating \eqref{calc:262a}, as in Proposition~\ref{calcs:F1.22}.

Scale to \(D=k-1/4\) as in Lemma~\ref{calc:255uv}. In the remainder of this proof all strict initial margins tend to infinity in these scaled units. We use the trace deformation in Proposition~\ref{calcs:F1.22}. We use its interpolated \(M_t\), adding the constant coefficientwise difference at zero to make \(M_0=M\). This keeps the comparison with the split monic \(M_*\) to relative weight \(>D/2-15\). For the low inputs take a common integral height \(h\) above their heights but below \(D\) with increasing margin, as in Proposition~\ref{calc:255um}. The true split equalities are \eqref{eq:calculation-200} by \eqref{eq:calculation-91}, with the two arithmetic labels of Lemma~\ref{calc:255ul} and the two compact labels of Lemma~\ref{calcs:E2.10}, using \(M_*\) and the moving quartic. The extra \(q\) works by the actual two determinants
\begin{equation*}
\fitmath{.987\linewidth}{\det Z_1(q)\det Z_2(q)
                =\chi(q)^{-4}\,\Lambda_1(Nq)\Lambda_2(Nq).}
\end{equation*}
There is no dependence on their valuation normalizations in these low ratios.

Keep the first relation by adjoining the four cancelling pairs of Proposition~\ref{calcs:F1.13}, with the constant-term modification of Proposition~\ref{calc:255un} if \(q\) is present. The assumptions for this lifting are exactly the bounds just obtained: the reciprocal monic has unit leading coefficient, the constant of \(M_t\) has fixed leading digit, its roots have heights between \(k-1\) and \(k\), and \(D-h\) can increase arbitrarily slowly compared to the initial scaled gaps. The relation in the algebra of \(M_t\) remains ordinary with increasing margin, and so does that in the algebra of \(M_*\), since all varying arguments gain at least \(k-1-h\) before the change of monic. The trace displacement \eqref{eq:calculation-173} cancels exactly the change in the product of the \(\beta_1(s^4 M_t(w))\)'s. The estimate for \(\Delta\) on the two boundaries there can now use \(D/2-25\); all lost constants are absorbed by the increasing margins. This eliminates the unknown true monic on the punctured disc.

\proofstep{2}{Ordinary bounds for the compact argument}\hypertarget{proofstep:6441896}{}  At \(t\ne0\) the resulting left side is independent of the two split labels when the prescription of Lemma~\ref{calcs:E2.10} is fixed. Vary either label arbitrarily by all characters trivial from grade \(r+1\). By the split equality, the total argument
\begin{equation*}
\fitmath{.987\linewidth}{U=(Nq)\prod_w (g_w(\beta)/g(\beta))^{e_w}}
\end{equation*}
uses only that grade and higher on each factor, with \(e_w\) the signed multiplicities including the extra pairs. Write \(U-1=x_0(b)+x_1(b)b_y\) as in Lemma~\ref{calcs:E2.10}. Then
\begin{equation}\label{eq:calculation-202}
\fitmath{.86\linewidth}{v_E x_0,\quad v_E x_1+\nu\ \ge r+1 .}
\end{equation}
Indeed on the two factors the orders of the second term differ by one, whereas the orders of the first term are the same. At least one evaluation attains the smaller of the two bounds.

These coordinates are regular also at zero. For example \(g_w(\beta)/g(\beta)=1-Q_w(b)/b_y\), and the inverse of \(b_y\) is \((b_y-{\sf B}(b))/{\sf A}(b)\). Affine multiplication in the four coordinates respects weights \(0,1,\nu,\nu+1\), by \(f(b)=\varpi b_y\) and \(b_y^2={\sf A}+{\sf B} b_y\). An affine element of fixed leading digit has a regular inverse at the opposite weight: use its inverse in \(E\) with geometric correction of gain \(\nu\). The ratios here have increments of increasing positive weight, since their displacements have order above \(\nu\) by increasing margins. This follows from Lemma~\ref{calcs:E2.10} and the distance bound there, choosing the normalized representative from grade \(r\); in the common group the companion correction begins at the order \(m\) minus the height of the label change when that height is \(<a\). Thus the inverses and all powers are regular. The bounds \eqref{eq:calculation-202} pass to zero by varying the residue extension. Now \eqref{eq:calculation-88} gives one regular expression for the whole action, including the trace correction on both sides of the specialization. The comparison at zero uses the recursive grade, since \(r+1>R/2\).

All prefactors are regular trace phases by Lemma~\ref{calcs:F1.21}: \(f_\beta(\gamma_w)\) and \(f_\beta(\gamma)\) have the same fixed odd leading digit, and \(M_t(w)\) has fixed leading digit. The fixed valuation and residue factors of the two test labels cancel by \eqref{eq:calculation-195} and their central actions; for \(q\) all extra values are principal. We apply the trace specialization of Proposition~\ref{calcs:F1.13} and descend the odd power. This proves every required relation. Extension and generation after tame scaling as in Proposition~\ref{calcs:F1.14} give \eqref{eq:calculation-200}, \eqref{eq:calculation-201}, including the norm rule in the towers. Notice that no splitting of the recursive quartic label into two independently chosen characters was assumed at zero.

\proofstep{3}{Conjugate invariance of the ordinary polynomial}\hypertarget{proofstep:6444787}{}  For the indicated residue extension of the prescription and a valuation normalization by \eqref{calc:262a}, the raw roots at all the indicated inducing changes now agree by the odd standard quotient, with all slopes as in \eqref{calc:253c}. To see that the conjugate twist has the same ordinary polynomial, apply Proposition~\ref{calcs:F1.22} to the conjugate inducing tests. The coordinate changes by
\(w\mapsto -H+(s^\sigma/s)w^\sigma\):
the conjugate inducing change is \(\beta_1^\sigma/\eta\), and \(H\) is ordinary on these grades since \(D>L\). This preserves the range. The two shallow arguments are conjugate, since the shallow lines correspond by conjugation and the two induced tests are identical. Thus the conjugate transformed monic agrees through relative weight \(D/2\) by the uniqueness in Proposition~\ref{calcs:F1.22}, using the raw factor \(s^4\) on both sides. Equivalently this is the monic of \(-H+(s^\sigma/s)G^\sigma\). The ordinary alignment, generation of the principal character on the aligned field, and the unramified twist argument of Proposition~\ref{calcs:F1.14} now apply verbatim: normalized roots coincide in every odd tower, the residue action is unchanged by conjugation, and the remaining twist has both square and \((4D+4i)\)-th power one. This gives the asserted actual equality and both extensions. The construction does not presuppose a tame restriction theorem for the arithmetic odd quartic.
\end{proof}

\begin{lemma}[Exact crossing by residue interpolation]\label{calcs:F1.24}\label{calc:255uy}
In the setup of Proposition~\ref{calc:255uw}, including \(u=m\), the prescribed odd tame scaling and interpolation produce ordinary polynomials \(M_t\) with the exact split factorization
\begin{equation}\label{eq:calculation-203}
\fitmath{.86\linewidth}{M_t(W)=N(W-z-C_1)\,N(W-C_2)\qquad(t\ne0),}
\end{equation}
where \(C_1,C_2\) are the ordinary coefficients of the two quadratic factors. At weight \(-k\) we have, to increasing relative precision,
\begin{equation}\label{eq:calculation-204}
\fitmath{.86\linewidth}{M_t(W)=W^2(W-z)^2+M(0).}
\end{equation}
The construction works through changes of the ordinary quadratic field.
\end{lemma}
\begin{proof}
We apply Lemma~\ref{calc:255uv}, arranging
\begin{equation*}
\fitmath{.987\linewidth}{D=k-1/4,\quad k=2n,\qquad d_2=k-1/2,\quad S_2=2r .}
\end{equation*}
Thus \(4D\equiv7\bmod 8\). All margins coming from strict original inequalities may be taken arbitrarily large. As well as powers of 7, one preliminary totally tame cubic is allowed, since \(3,-1\) generate the odd classes modulo eight. We specify the use of this cubic below.

Take \(z=[t]\pi_P^{-k}\) with \(t\) a variable residue, and use the inducing change \(\beta_z\) ordinary at \(z\) above \(n\), with regular digits as in Lemma~\ref{calc:255uu}, trivial at zero. Write \(T_z,f_z=f-\varpi Q_z,\chi_z,\gamma_z\) as there with normalized agreement from grade \(r+1\). At \(t\ne0\), \(v_E Q_z=\nu\), and the leading coefficient is a fixed nonzero multiple of \(t^2\). Indeed the norm change \(N(sz)\) in \(N(B+sz)\) has relative grade \(2(A-k)=\nu\). The cross trace and the change of trace have relative grades at least \(m-k>\nu\), using the break \(i\); the normalized companion correction has grade \(\ge a>\nu\). We use
\({\sf B}_t={\sf B}+Q_z,\qquad {\sf A}_t={\sf A}.\)
The original \({\sf B}\) has order above \(\nu\) with increasing margin. In the split equations \eqref{eq:calculation-87}, \(Q_1-Q_z\) and \(Q_2\) have order \(\nu+1\) with the same leading residue, a fixed nonzero multiple of \(t^{-2}\). In fact \(Q_1-Q_z=-Q_2\) up to increasing relative precision, by the second split equation.

Over \(P\) put \(Z_j=T_j|_{W_P}/\chi\) as in Proposition~\ref{calcs:F1.22}. The two parameters
\(Z_1/\beta_z,\qquad Z_2\)
are odd quadratic of depth \(d_2\), by the even-distance comparisons \eqref{eq:calculation-89} and the restriction argument of Lemma~\ref{calc:255up}. The conjugate ratio of \(\chi\beta_z\) still has height \(L\), since \(k-i<L\). We seek a regular monic \(M_t\) with \(M_0=M\) as in
Proposition~\ref{calc:255ux}, using ordinary coefficients
\(C_j\) of these two odd quadratics at \(\psi_P^\circ\).
In particular, \eqref{eq:calculation-204} gives \(M_t(z)\)
and \(M_t(0)\) the same fixed leading term of order \(-4k+1\).

\proofstep{1}{Recovering the last digit}\hypertarget{proofstep:6449541}{}  We first use any actual \(C_j\), writing \(M_*\) for the product on the right. Take a probe \(w\) of height \(k\) whose leading residue is different from 0 and \(t\). We use a true \(\beta_w\) ordinary at \(w\) above \(n\), and normalize \(T_w\) from grade \(r+1\). Both distances to the two split sources have \(S=S_1\), hence no angular sum. Vary the probe by \(\beta_0\) of height \(\le n\). On the two compact factors \eqref{eq:calculation-89} gives exactly
\(\beta_0(\mathcal{W}_w(f_{\beta,t}(\gamma_w))),\)
with \(f_{\beta,t}\) the moving quartic monic for the unscaled coefficient. Since \(n<r\) and \(n<L\), the calculation for shallow labels in Proposition~\ref{calcs:F1.22} applies. This time the argument can have even order, namely \(l=-4k-4i\). For \(a_0+a_1\gamma_w=f_{\beta,t}(\gamma_w)\), the map is \(a_0+a_1 B_w\) plus the adjoint of \(a_0a_1\) on \(v_P x\ge-l-i-n\), as in \eqref{eq:calculation-168}. To verify it, substitute \(a_1 x\) in \eqref{eq:calculation-162}. Its order is at least \(A-n>A/2\) and strictly above \((2h-i)/2\) for a ratio of ground height \(h>m/2\), by \(v_Pa_0\ge l\). The norm pairing is additive by \(A/2>n\); the correction gains at least \(L/2\). The calculation for integral ratios uses the same bounds, giving zero pairing. Thus this representative is regular even at the omitted residue parameters: the affine coordinates have the same lower weight bounds everywhere and no variable leading denominator is used in taking this adjoint.

On the arithmetic side there are two high scalar twists of the odd quadratics with scalar coefficients \(V=z-w,-w\). Their joint variation is
\begin{equation}\label{eq:calculation-205}
\fitmath{.86\linewidth}{\beta_0\big(s^4 M_*(w)(1+e_{z-w})(1+e_{-w})\big),}
\end{equation}
where \(e_V\) is the characteristic digit on grade \(n\) for the pairing
\(\psi_P^\circ(Vxy)\). In fact in the upper quadratic formula the squared scalar root is multiplied by \(\beta_0((sV)^2(1+e_V))\): the square of the normalized middle sum is its refinement at \(e_V\) as in \eqref{eq:calculation-185}. The remaining variable action gives \(\beta_0(N(1+C_j/V))\), and \(V\) does not change. This proves \eqref{eq:calculation-205}. The residue coordinate of \(e_V\) is a fixed multiple of the inverse square root of the leading coordinate of \(V\).

The recovery and change-of-probes argument in the proof of Lemma~\ref{calcs:F1.16} applies at relative precision \(n+1\). Here \(d_2<k\), so after division by \(s^4\) the two corrections in \eqref{eq:calculation-205} use the same leading polynomial \(w^2(w-z)^2\); its square factors cancel the inverse square roots. Thus \(M_*(w)\) is recovered through relative grade \(n\) at weight \(-4k\), regularly on the entire residue line. Four probes and the normalized unit Vandermonde give a regular monic with coefficient errors of weight at least \(n+1\) at \(-k\); changing probes extends this precision to the omitted residues and to zero. This is why the middle variation is retained even though the compact side has no angular sum.

\proofstep{2}{The constant of specialization}\hypertarget{proofstep:6453014}{}  At zero this monic is invariant through that precision under the large odd Galois scaling group. Indeed the probe formula at zero is covariant for every probe, and uses only its coefficient and the normalized mark. For precision about the choices, a different inducing extension at fixed \(w\) changes the compact label only in heights \(\le n\), so the same polynomial works. Two normalized polynomial corrections differ in relative grade at least \(m-r\) by Lemma~\ref{calcs:F1.21}, which exceeds \(\nu+n\) by an increasing margin. Their effect on the affine evaluation is invisible through grade \(n\), including the adjoint. Thus the covariance holds also when the uniformizers used to specify the digits vary. Average the specialization over the odd group. On the low probes of Proposition~\ref{calcs:F1.22} it agrees with the previous interpolation to relative coefficient weight \(>D/2-15\): at nonzero parameters both calculate the same low variations and the congruences pass to zero. Here the unsquared high scalar middle variation of \eqref{eq:calculation-205} is absent for the low probes with variations of height \(\le(k-3)/2\).

The final-scaling argument in Lemma~\ref{calcs:F1.16} gives agreement of the averaged coefficients with the embedded \(M\) through relative weight \(n+2\) at \(-k\): the cutoff has the same odd-eighth separation from the coefficient lattices, and the change from \(-D\) to \(-k\) costs at most one. Adding the constant coefficientwise difference at zero therefore makes \(M_0=M\) while preserving the error bound \(n+1\).

For clarity, if a preliminary cubic was needed, the ordinary polynomial over that cubic agrees through its strict cutoff with the embedded original one. For quadratic marks use \eqref{calc:287a}, also for a nonnormal cubic; the principal action lifts by norm and the central action is fixed. The normalized prescription at any embedded change lifts by the norm calculation in Proposition~\ref{calcs:F1.22} (expand the elementary symmetric products in a tame normal closure). Thus the shallow argument \eqref{eq:calculation-198} embeds to the scaled precision: the affine expression and adjoint lift by trace, independently of the two valuation actions. Compare the two monics after arbitrarily large common Galois scalings by powers of 7, formed over the original field and then composed with the cubic. Four embedded probes from the first field, at heights within a bounded number of grades of \(D\), give agreement with bounded loss in the final scaled units by the same Vandermonde argument. Dividing back proves the assertion since the cubic cutoff is still an odd eighth. The ordinary lift of the original quartic label uses the first norm expansion of Proposition~\ref{calc:255tb}, which does not require normality. No descent of an arithmetic quartic along a nonnormal extension is being used.

\proofstep{3}{Exact factorization on the quadratic discs}\hypertarget{proofstep:6455981}{}  Use the coprime Hensel factors of step~(5) of
Lemma~\ref{calcs:F1.16} in the same scaled coordinate.
The precision \(n+1\) gives relative precision at least
\(n+1/2\) on the centred linear term and \(n\) on the
constant term. Both exceed \(d_2/2=n-1/4\), proving
\eqref{eq:calculation-203} with the true labels.

\proofstep{4}{The estimate for the principal argument}\hypertarget{proofstep:6456689}{}  We include the check of \eqref{eq:calculation-204}, since at \(u=m\) the formal gap \(a-\nu\) alone does not tend to infinity. First the traces of both \(C_j\) have heights below \(k\) by increasing margins. For a matched pair with distance \(S_2\), the ground determinant quotient of the two quadratic sources has height \(\le S_2/2\): on ground increments of larger grade their normalized values agree and the trace difference has height \(\le S_2/2\) by the displacement order \(\nu+1\). After norm transfer to \(P\) its height is at most \(\max(i,S_2-i)\), by the norm filtration. The other determinant term is the inverse conjugate ratio at the corresponding test, of height \(L\). All three bounds are below \(k\) by increasing margins. Reading the determinant on grades \(>d_2/2\) proves the trace assertion.

Next \(N C_1,N C_2\) agree to increasing relative precision. Vary the two respective matched tests \(T_z,T\) by arbitrary inducing changes of height \(\le n-1\). The angular sum in each comparison \eqref{eq:calculation-89} stays fixed since \(n-1<r\). Thus \(s^2 N C_1,s^2 N C_2\) are respectively the shallow images of
\begin{equation*}
\fitmath{.987\linewidth}{-\varpi^{-m}(Q_1-Q_z)(z_z),\qquad
           -\varpi^{-m}Q_2(z_E),}
\end{equation*}
where \(z_z=\varpi^a\gamma_z\). These have matching affine coordinates to increasing relative precision by \eqref{eq:calculation-87} and the bound on the fixed \({\sf B}\), using also the increasing order of 2. The two affine images agree to that precision since \(B_z/B-1\) has increasing order and both adjoints gain \(L/2\). The same low variation at \(w=0\) on the product gives \(s^4M_t(0)\) equal to the original shallow argument through increasing precision, since \(f_{\beta,t}(\gamma)\) is fixed. This proves the constant assertion. Expanding \eqref{eq:calculation-203}, the two extra quadratic coefficients cancel to increasing precision by the equality of norms just proved, and the odd terms are negligible by the traces. This proves \eqref{eq:calculation-204} and its assertion at \(z\).

\proofstep{5}{Precision of splitting and label transport}\hypertarget{proofstep:6458809}{}  Write \(Q_i\) as affine polynomials in the companion coordinate. In the second splitting equation of Lemma~\ref{calcs:E2.10} the product of the two linear coefficients times \(\varpi\) has order at least \(v_1+v_2\). Substituting \(Q_2=-{\sf A}/Q_1\) therefore gains at least one grade on differences, also when \(v_2=a\). In \eqref{eq:calculation-88} the errors of order \(r+1+\nu\) in the trace argument must be canceled against the additive trace. Their products with a varying increment have order \(\ge 2r+2+\nu=m+1\). For \eqref{eq:calculation-202} the two valuations of the \(x_1Q_i\) terms differ by one. If \(x_0\) cancels the term of smaller valuation, the other evaluation has that same valuation, so the two simultaneous inequalities follow without extracting a varying root at zero.

In Lemma~\ref{calcs:F1.24} the normalized variation on the two high scalar twists uses the characteristic shifts in both middle sums. In the correction on the last grade the product at a probe with leading digit \(x\) is proportional to \(x^2(x-t)^2\). Its products with \(x^{-1/2}\) and \((x-t)^{-1/2}\) are polynomials after perfection, with no choices of square roots in the local field. Four distinct probes therefore recover all four coefficients up to error \(n+1\) at \(-k\), including at an excluded parameter by the second set of probes. On either quadratic disc the loss in opposite-factor division is \(2(k-d_2)=1\). The remaining \(n\) is strictly larger than \(d_2/2=n-1/4\). This is the reason for imposing even \(k\) in this step. For the relations with fixed strict gaps the precision in
Proposition~\ref{calcs:F1.22} suffices. These implications use the rank-two angular formula \eqref{eq:calculation-89} and the uniform normalized test construction of Lemma~\ref{calcs:F1.21}.
\end{proof}

\subsection{Determinants and the paired comparison}

\begin{proposition}[The inducing determinant above the scalar Swan]\label{calcs:F1.25}\label{calc:255uz}
With Proposition~\ref{calc:255ux}, put \(\nu_P=\det Z\cdot\chi^4/(\omega_\Pi\circ N_{P/F})\), unramified. Then
\begin{equation}\label{eq:calculation-206}
\fitmath{.86\linewidth}{\nu_P^{\,4D+4i}=1 .}
\end{equation}
Thus the unramified ambiguity preserving the marked normalization has a unique choice with \(\nu_P=1\). This includes the endpoint \(u=m\).
\end{proposition}
\begin{proof}
\proofstep{1}{The two pairs of standards}\hypertarget{proofstep:6461256}{}  We apply Lemma~\ref{calc:255uy}, writing \(\beta=\varpi^{-a}b\) in the moving algebra, \(f_{\beta,t}\) its monic, \(g,g_z\) the unscaled test monics as in Proposition~\ref{calcs:F1.23}. Write \(\lambda_*\) for the arithmetic product label with the first odd quadratic twisted by \(\beta_z\), and \(\Lambda_*\) for the compact split product. As in Proposition~\ref{calc:255uq}, multiply the four true quadratic comparisons at \(T,T_z\) and square. On \(t\ne0\) this gives
\begin{equation}\label{eq:calculation-207}
\fitmath{.86\linewidth}{\begin{aligned}
 \frac{\psi_P^\circ(4\tr_{M_t}W-8z)\,
                   \beta_z(s^4M_t(z))^2}
      {\lambda_*((s^2W(W-z))^2)}
   ={}&\psi_F(8\tr\beta-8\Tr\gamma
                                  -8\Tr\gamma_z)\\
      &{}\cdot
   \frac{\chi_E(f_{\beta,t}(\gamma))^2\,
                   \chi_z(f_{\beta,t}(\gamma_z))^2}
        {\Lambda_*((g(\beta)g_z(\beta))^2)}
                              \mathcal{I}_{1z}^2\mathcal{I}_{20}^2 .     
 \end{aligned}}
\end{equation}
Indeed the left is \eqref{eq:calculation-188} by the exact factors, including the opposite high scalar twists. On the right use \eqref{eq:calculation-89}; only the two even distances contribute middle factors. In particular neither the test traces nor the arguments of the two different test labels have been identified.

Choose
\(q=-(s^4M(0))^{-1}\) in the original field. Insert \(q\) into the left denominator and \(Nq\) into the right denominator, multiplying the left numerator by \(\chi(q)^{-4}\), by the two determinants. As in Proposition~\ref{calcs:F1.17}, choose a preliminary generation making \(q(sG)^4\) times low factors exactly 1, then scale as in Lemma~\ref{calcs:F1.24}. Multiply by the signed low ratios of \eqref{eq:calculation-200}, using their split versions. The two arguments are now
\begin{equation*}
\fitmath{.987\linewidth}{A_P=q(s^2W(W-z))^2 H_P(W),\qquad
      A_D=(Nq)(g(\beta)g_z(\beta))^2 H_D(\beta)}
\end{equation*}
with the products of low factors as in Proposition~\ref{calcs:F1.23}. By \eqref{eq:calculation-204} the first multiplier differs from 1 to increasing order in the moving algebra. Hence the four additional cancelling pairs of Proposition~\ref{calcs:F1.17} make \(A_P=1\) exactly modulo \(M_t\), with regular digits and cancellation at zero. As in the correction to Proposition~\ref{calcs:F1.17}, order one is the constant valuation of the normalized forward monic at \(-k\). The reciprocal monic has constant valuation \(-1\) at \(k\). We use \(k-1\) on the reciprocal variable, giving constant valuation three and integral reduction to the fourth power. This costs bounded precision, and the auxiliary gap is chosen as in Proposition~\ref{calcs:F1.17}. Here there is no polynomial displacement term: \eqref{eq:calculation-203} is exact.

\proofstep{2}{The two characteristic values}\hypertarget{proofstep:6464160}{}  On grade \(r\) of the affine coordinates take the common characteristic digit \(e\) for the two polars of \eqref{eq:calculation-90}. It exists since the leading displacements \(Q_1-Q_z,Q_2\) agree. Their trace coefficients in residue coordinates are a fixed multiple of \(t^{-2}\), so \(e\) is a fixed multiple of \(t\) on this grade, by the same trace computation as in \eqref{eq:calculation-189}. Choose a pure affine lift \(e(b)\) vanishing at zero. With \(e_0=e(z_E), e_z=e(z_z)\), we have
\begin{equation}\label{eq:calculation-208}
\fitmath{.86\linewidth}{\mathcal{I}_{1z}^2\mathcal{I}_{20}^2
   =\frac{\chi_z(1+e_z)\chi_E(1+e_0)}{\Lambda_*(1+e(b))}
      \psi_F\big(\tr(\beta e(b))-
             \Tr(\gamma_z e_z)-\Tr(\gamma e_0)\big).}
\end{equation}
In fact the square of each sum equals its refinement at the characteristic digit, by the translation orthogonality in Proposition~\ref{calcs:F1.17}. The last additive terms in \eqref{eq:calculation-90} have the same value there and cancel: each has matrix grade at least \(-m+2r+\nu+1=0\) and the grade-zero traces agree by the common leading displacement and identical graded chains. The normalized quotients give exactly \eqref{eq:calculation-208}.

All arguments apart from the single denominator \(\Lambda_*((1+e(b))A_D)\) are now independent of the free extensions of the two split labels. Hence the two evaluations of \((1+e(b))A_D\) lie in grades \(\ge r+1\) by variation. Apply \eqref{eq:calculation-202} and \eqref{eq:calculation-88}. The four coordinates are regular: in addition to the low calculations one uses the polynomial identity
\begin{equation*}
\fitmath{.987\linewidth}{g(\beta)g_z(\beta)
                    =\varpi^{-2m}({\sf A}(b)+{\sf B}(b)b_y).}
\end{equation*}
The same bounds hold at zero and the same formula gives the true compact label. The two test arguments before squaring in \eqref{eq:calculation-207} have fixed odd leading digit: at \(z_z\) the affine numerator is \(-{\sf A}(z_z)-{\sf B}(z_z)Q_z(z_z)\), at \(z_E\) it is \(-{\sf A}(z_E)\). Thus Lemma~\ref{calc:255uu} gives regularity of all remaining test evaluations, including \eqref{eq:calculation-208}, and the arithmetic argument has fixed leading digit by \eqref{eq:calculation-204}. We apply the trace specialization of Proposition~\ref{calc:255um}. For this step a fixed residual constant is harmless: taking arbitrarily large relatively prime odd unramified degrees shows that the constant itself is 2-primary, since its powers are trace phases. We apply the constant-term argument of Proposition~\ref{calc:255uo}.

\proofstep{3}{Descent of the resulting equality}\hypertarget{proofstep:6466811}{}  At zero remove the preliminary low equalities. If a nonnormal cubic occurred, their embedded versions are still the required powers. Indeed their principal actions transfer by norm, their normalized agreement by Proposition~\ref{calc:255uw}, and the only extra issue is the ratio of values of the two quadratic labels on arguments of the same odd order. The value at the embedded coefficient relative to the marked value has the cube rule by \eqref{calc:287c} and the actual standards: in the ratio for the inductions from \(P\), the induction constants cancel and the inducing lines have the same leading character of height \(A\). Thus the tame permutation correction in 4.9 cancels, since its determinant is tame and the two leading arguments agree. Equivalently in the nonnormal cubic the determinant is unramified and the two conductors agree. The remaining ground and principal evaluations have the power rule by the centre and \eqref{calc:287a}. This proves the assertion on the low ratios without making a separate claim of an unsigned norm lift on valuation. On the arithmetic side of these embedded low equalities use the embedded monic and the normed principal label; generation was done before the optional cubic.

The result in the original notation is
\begin{equation}\label{eq:calculation-209}
\fitmath{.86\linewidth}{\frac{\psi_P^\circ(4\tr_K G)\,\chi(q)^{-4}}
      {\lambda(q(sG)^4)}
 =
 \frac{\psi_F(8\tr\beta-16\Tr\gamma)\,
                       \chi_E(f_\beta(\gamma))^4}
      {\lambda_D((Nq)g(\beta)^4)} .}
\end{equation}
Both denominator arguments are principal, on the right by the preceding grade bound after adjoining principal factors. The powers used for descent are odd, and the discrepancy is 2-primary. To check the last assertion for the valuation terms, write \(x=f_\beta(\gamma)\). The leading affine image of \(x\) is that of \(-q^{-1}\) by Proposition~\ref{calcs:F1.22}. Divide \(x^2,q^{-2}\) by the same ground element of their common order. Their residues agree by the affine transfer of leading squares, since the norm coefficients of \(B,\gamma\) have the same leading term. Thus \(\chi_E(x)^4\chi(q)^4\) is 2-primary by \(\chi_E|_{F^\times}=\kappa\,\chi|_{F^\times}\). The fourth power of the marked test value also lifts across the optional cubic by the principal and central actions alone. This proves the descent in \eqref{eq:calculation-209}.

By \eqref{calc:262a} and the odd standard normalization in Proposition~\ref{calcs:F1.23}, \eqref{eq:calculation-209} is precisely \(\nu_P(q)=1\). Since \(v_Pq=4D+4i\) is odd, this proves \eqref{eq:calculation-206}, and fourth powers permute the remaining normalizing twists. The determinant over the ground field still requires the second mark.
\end{proof}

\begin{proposition}[Individual and paired comparisons in the upper range]\label{calcs:F1.26}\label{calc:255va}
With the choice Proposition~\ref{calc:255uz}, both extensions satisfy \eqref{eq:calculation-177} with discrepancy one. In particular this gives every individual induction from \(P\), and the complete paired comparisons at all other fields and at the scalars.
\end{proposition}
\begin{proof}
We give the argument since the angular test away from the minimum is different from the one at the split slopes.

We use the two lists in Proposition~\ref{calcs:F1.15} and the same \(S,C,c,h\). For the arithmetic expressions use \eqref{eq:calculation-178}, \eqref{eq:calculation-179} with \(M\) of Proposition~\ref{calc:255uw} for its quartic polynomial, and \(\omega|_{F^\times}\) there replaced by
\(\omega_{\rm rel}=\omega_\Pi/(\det T)^2 .\)
Indeed \(\det Z=\eta^{-2}(\omega_{\rm rel}\circ N)\) by Proposition~\ref{calcs:F1.25}. For the split comparison use \(M_*\) and the product of the two determinants divided by \((\det T)^2\) on \(F\). The proof of these arithmetic expressions there depends only on the two sides of \(D\), and the same projection applies. As there, \(h<D\) gives minimizing tests and \(h>D\) gives the others. We use \eqref{calc:248a}, \eqref{calc:249a}, \eqref{calc:253c}: for a same-Swan test with \(h>L\) the distance from \(T\) is \(2h-L\), strictly on one side of \(R\); heights at most \(L\) give a distance at most \(L\). This proves the conductor assertions as well.

Write \(\gamma_j,\chi_j,g_j\) for the coefficients, labels and monics of the listed tests, with separate scalar factors in a split test. We use a dual test in the root and its positive coefficient in this notation. Write \(d_j\) for its rank; \(\sum d_j=2c\).

\proofstep{1}{Compact products below \(D\)}\hypertarget{proofstep:6471428}{} Suppose \(h=\operatorname{depth}_P S<D\), with \(S\) as above.
This is the relative depth after removing \(\chi\).
Divide the compact product by the marked value to power \(c\). By \eqref{calc:262a} the result is
\begin{equation}\label{eq:calculation-210}
\fitmath{.86\linewidth}{\frac{\psi_F(4c\Tr\gamma-4\sum_j\Tr\gamma_j)
            \prod_j\chi_j(f_\beta(\gamma_j))}
       {\chi_E(f_\beta(\gamma))^c\lambda_D(H_D(\beta))},
  \qquad H_D(X)=\prod_j g_j(X)/g(X)^c .}
\end{equation}
Indeed at each maximizing polynomial we may take the test with normalized agreement as in \eqref{eq:calculation-313}. For an arbitrary given test the last-column adjustment of \eqref{eq:calculation-196} does this: that adjustment of a given label uses only the ordinary group, not induction. The resulting presentation uses the same compact \(\beta,\lambda_D\). After scaling, its polynomial displacement has order above \(\nu\) with increasing margin, and the agreement extends down to grade \(r\) of Lemma~\ref{calc:255uv}. For the latter, take the norm of an increment there. Its trace rounds into the original prescribed group and all terms of degree at least two transfer after normalization: affine products and the trace comparison gain the scaled displacement order \(v\), with \(2r+v>m\). More explicitly the norm increments in the two fields differ after affine identification by order \(\ge 2r+v\); the additive normalizations on the products of at least two increments agree by the same inequality. When \(u=m\) the original test is in the common group and the same estimate uses the normalized displacement of order \(\ge a\) before scaling. Thus \eqref{eq:calculation-89}, \eqref{eq:calculation-90} give exactly \eqref{eq:calculation-210} on the two split sources after multiplication: the even angular term is identical to that at the mark.

\proofstep{2}{Reference quotients above \(D\)}\hypertarget{proofstep:6473207}{} Suppose \(h=\operatorname{depth}_P S>D\). Divide the compact roots by the squared reference roots of \(T\) at the same tests. The answer is
\begin{equation}\label{eq:calculation-211}
\fitmath{.86\linewidth}{\frac{\psi_F(2c(\tr\beta-2\Tr\gamma))\,
         \prod_j\chi_E(g_j(\gamma))^2
             \chi_j(f_\beta(\gamma_j)/g(\gamma_j)^2)}
      {\lambda_D(\prod_j g_j(\beta))}.}
\end{equation}
For unequal depths this is Proposition~\ref{calc:255as}, Proposition~\ref{calc:255bc} and the corresponding unequal quadratic formula, and \eqref{calc:257b} for each scalar. For equal depth take the representative of Lemma~\ref{calc:255aw}. There \(g_j(\beta)=\varpi^{-m}X,\ g_j(\gamma)=-\varpi^{-m}Q,\ f_\beta(\gamma_j)/g(\gamma_j)^2=-M'/Q'^2\) with \(M'\) the test expression denoted by \(M\) there. This proves \eqref{eq:calculation-211}, including its trace sign.

The same expression at the moving quartic, with the product label and the same fixed \(T\), is exactly the split quotient. For unequal depths this follows by multiplying the two genuine quadratic formulas. At equal depth let \(v<a\) be the test displacement from \(T\) and \(S'=m-v>R\). In the scaled calculation \(S'-S_1\) tends to infinity. At \(v>0\) the representative condition of Lemma~\ref{calcs:E4.40} says precisely that the normalized laws agree on grades \(>S'/2\): apply the identity for \(\theta\) preceding \eqref{eq:calculation-91}, whose last term vanishes on those grades. The two split sources have this same agreement from \(r+1\), so we can apply \eqref{eq:calculation-89} to each. If \(S'\) is even, \eqref{eq:calculation-90} gives the very same refinement as for \(T\): its middle grade exceeds \(r+1\) and the leading displacements are unchanged. For \(v=0\) the single cell of \eqref{calc:270d} gives \eqref{eq:calculation-89} directly with no angular factor, the two constant phases being \(\psi_a(-\varpi Q_1)\) as in Lemma~\ref{calcs:E2.10}. The same statements apply to each listed test independently. Multiplication and division by the squared reference therefore give precisely \eqref{eq:calculation-211}. This checks the split identity even when the angular factor of the reference root is nontrivial.

\proofstep{3}{Specializing the two principal arguments}\hypertarget{proofstep:6475415}{}  In \eqref{eq:calculation-211} multiply through on both sides by \(\omega_{\rm rel}(N a_C)\), \(a_C=N_C(-s C)\) as in Proposition~\ref{calcs:F1.15}. Thus the left arithmetic denominator no longer uses that determinant and on the compact side use
\begin{equation*}
\fitmath{.987\linewidth}{H_D(X)=\prod_j g_j(X)/(N a_C)}
\end{equation*}
in the field label, with the additional fixed numerator multiplier \((\det T)(N a_C)^{-2}\). We use exactly the same operation on the split comparison. This removes all dependence on the free split actions apart from their evaluation at \(H_D\).

Cancel the arithmetic principal argument \(H_P\) of \eqref{eq:calculation-178} or \eqref{eq:calculation-179} at the target by the generation of Proposition~\ref{calc:255ux}, using signed low ratios \eqref{eq:calculation-200}. We use further scaling with both split slopes strictly on the same side of \(h\) with increasing margins. Keep the first argument 1 modulo the interpolated monic by four extra pairs, as in Proposition~\ref{calcs:F1.15}, which treats also the negative powers in the high expression. All ordinary representatives on embedding can be retained by Proposition~\ref{calc:255tb} and the quadratic norm calculations of Proposition~\ref{calcs:F1.15}. We use the weak interpolation of Proposition~\ref{calcs:F1.22}, with its constant adjustment as in Proposition~\ref{calcs:F1.23}; no crossing is needed. The identity \eqref{eq:calculation-182} including its residue at infinity eliminates the monic error on the split side, since the fixed loss of 15 grades is absorbed by the increasing margins. This leaves a first side independent of both split labels. Thus their entire second argument, including the newly inserted low factors, satisfies \eqref{eq:calculation-202} by variation.

For the coordinate calculation in \eqref{eq:calculation-210} use the principal ratios of Proposition~\ref{calcs:F1.23}. In \eqref{eq:calculation-211} only a polynomial and a fixed scalar divisor have been added to those calculations, so the four coordinates are regular to any fixed precision. Their bounds pass to zero and \eqref{eq:calculation-88} gives the true label. The remaining fixed test evaluations are regular since their arguments have fixed leading terms: below \(D\) it is the \(-{\sf A}\) term as in Proposition~\ref{calcs:F1.23}; above \(D\) the ratio \(f_\beta(\gamma_j)/g(\gamma_j)^2\) is principal, by the strict displacement or unequal-depth bounds. All residual principal evaluations and additive terms thus specialize by Proposition~\ref{calc:255um}. For any remaining fixed factors of unrestricted order use two towers here. Take ramification indices \(7^j\) and \(31^l\), with residue degrees \(3\cdot7^j\) and \(5\cdot31^l\), respectively. The residue fields contain the requisite roots of unity by \(2^3\equiv1\bmod7,\ 2^5\equiv1\bmod31\) and binomial lifting. Thus adjoining the indicated roots of the ground uniformizer gives Galois tame towers of relatively prime odd total degrees. Choose the parities of \(j,l\) to make \(4D\equiv3\bmod4\) after scaling. No parity condition on \(k\) is used here. The low cancellation and further scaling can be done within each tower. After removal of the low identities the discrepancy over the original field has both powers one, which suffices. This proves \eqref{eq:calculation-210}, \eqref{eq:calculation-211} against the two arithmetic formulas and proves the assertion. It does not individually separate the two partners at an unrelated field.
\end{proof}

\begin{proposition}[The ground determinant at a fixed inducing pair]\label{calcs:F1.27}\label{calc:255vb}
Let \(m\ge5\) be odd and assume \(m\le u<2m,\ 2L<u\), with an induced minimizing test in least-break presentation. There is a well-defined arithmetic class at the pair of fields \(P,P'\) with \(\det Y=\omega_\Pi\), giving all individual tests induced from these two fields and the paired identities Proposition~\ref{calc:255va} for each. Here \(P'\) is the unramified companion of \eqref{calc:306a}. We do not assert independence across different pairs here.
\end{proposition}
\begin{proof}
Take \(T'\) of \eqref{calc:306a}. It has the same inducing break and distance \(L\) from \(T\), and minimizes by \eqref{calc:248a}. We use the same compact quartic coefficient and full label for the two constructions: at the maximizing polynomial of \(T'\) choose its normalized representative by the last-column adjustment of \eqref{eq:calculation-196}, then apply \eqref{eq:calculation-313}. Write \(F_2/F\) for the unramified quadratic and \(B_2=PF_2=P'F_2\). By Proposition~\ref{calc:255bn}, on \(B_2\) the odd quartic from the first construction has embedded monic and signed norm label; \(4D\ge9\) here since \(m\ge5,\ L\ge3\).

Over \(F_2\) use the embedded \(\beta\), the unsigned norm lift of \(\lambda_D\), and the true lifted mark, with its signed norm label. This is an admissible compact presentation. Indeed the first norm expansion of Proposition~\ref{calc:255tb} works without oddness, and on principal units there is no sign. The same applies at \(T'\): normalized agreement lifts even across this extension by the expansion in Proposition~\ref{calc:255uw}, since the product errors gain the displacement grade and \(2d_0+\nu+1>m\). Thus the two presentations give the same compact class over \(F_2\), by Proposition~\ref{calcs:F5.1}. At each marked value of \eqref{calc:262a} the additional sign on the squaring is minus one, from the odd order of \(f_\beta(\gamma)\) in the quadratic label. This agrees exactly with Proposition~\ref{calcs:D6.3} on the arithmetic side. The determinants over \(B_2\) are also the required ones by norm lift.

Here are details for arbitrary inducing changes over \(B_2\). Equation \eqref{eq:calculation-200}, with the lifted labels, holds for all of them in its range. In fact its discrepancy with normed principal labels is a polynomial trace phase in the free digits of \(w\) by Lemma~\ref{calcs:F1.21} and the fixed leading terms in Proposition~\ref{calcs:F1.23}. The signs in the ratio cancel. To see that the test family in this assertion is the one with the lifted mark, choose the inducing changes by the extension construction in Lemma~\ref{calcs:F1.21} and apply \eqref{eq:calculation-195} over each residue extension, using the norm lift of the original inducing line and the true unramified lift of its mark. The adjoints and the normalized last-column correction are given by the same trace polynomials; the valuation signs of the original mark drop out in the normalized ratio. The identity holds for every odd unramified degree by Proposition~\ref{calcs:F1.23}. The trace orthogonality argument of Proposition~\ref{calc:255ur} gives it for every degree, including over each of the preliminary odd tame fields used for generation. Varying the shallow part at fixed \(w\) also gives the ordinary polynomial test Proposition~\ref{calcs:F1.22} there: equivalently apply the same argument to \eqref{eq:calculation-198}, whose digits are regular at every \(w\). Thus the embedded monic and normed principal character are precisely the canonical ones. The marked value and determinant fix the valuation action by coprimality. Applying Proposition~\ref{calcs:F1.26} over \(F_2\) gives all individual inductions from \(B_2\) for this same compact class, for the restriction of either original construction.

By induction the two arithmetic classes on \(B_2\) therefore have identical scalar standards and determinant. Twist by the inverse of the same inducing line there. Both quartics have odd Swan \(4D\), by the minimizing conductor and irreducibility as in Proposition~\ref{calcs:F1.18}. The odd scalar converse Proposition~\ref{calc:255bm} makes them equal. The intertwining line and free action argument of Proposition~\ref{calcs:F1.18} now gives exactly one common ground extension, and its determinant is the required one because the two restrictions of the determinant agree with the centre. In particular either individual sign at the other mark is detected by \eqref{calc:306a}.

\proofstep{1}{Independence of the minimizing mark}\hypertarget{proofstep:6483544}{}  If the ground residue field has at least four elements, all individual inductions from \(P\) and the determinant determine the restriction by Proposition~\ref{calcs:D6.2}, regardless of which mark from \(P\) is used, and the companion fixes the extension. For residue field of order two one can avoid any general even-degree independence of compact presentations, as follows.

When the two marks differ, first move the first presentation
to the full ordinary mark of the second. Step~(2) of the proof
of Proposition~\ref{calcs:F5.2} does this without changing
its lift. Use \eqref{eq:calculation-313} for the new maximizing
polynomial and then the specified last-column adjustment for
the new quadratic label. This applies since both marks
minimize for the given compact class. Now at one full ordinary
mark and centre the two presentations have identical lifts in every odd
unramified degree prime to \(q-1\), by
Lemma~\ref{lem:marked-presentation-descent}(1). Indeed the lift
there uses precisely the two norm labels. In particular this
holds in all sufficiently large odd prime degrees, with no
bound on \(e_F\).

Fixing the inducing line for the comparison over \(P\), the odd compact labels produced there lift to these odd unramified degrees by ordinary norm, by Proposition~\ref{calcs:F1.23}, Proposition~\ref{calc:255uz} and the power of the marked value. If two different marks in \(P\) were used, their inducing lines differ, after possible conjugation, by height \(<D\), by \eqref{calc:253c}. Transferring this twist on the odd compact type commutes with the lift: the coefficient translates by the ordinary scalar midpoint, the field is the same, the label uses the determinant, and the determinant twist is ordinary on the matrix grades \(>D/2\). Thus the two lifted odd compact types at one line have the same scalar standards by Proposition~\ref{calcs:F1.26} and the preceding compact independence. We apply Proposition~\ref{calcs:D6.2} in the enlarged residue field. Equality descends for the odd compact types: their polynomial precision descends coefficientwise, and the aligned principal actions as in Proposition~\ref{calc:255un} agree by taking the odd power on ground units. The common determinant and marked value supply residue and valuation. Hence the original restrictions are identical and the companion again fixes the extension. An unramified ground translate preserves the prescriptions and translates the result by the same character, by its powers on the centre and the marked standards.
\end{proof}

\subsection{Recovery of the recursive character and tame compatibility}

\begin{lemma}[Recovery of the recursive coefficients]\label{calcs:F1.28}\label{calc:255vc}
Keep Proposition~\ref{calc:255vb}. Two compact classes with the same arithmetic output have identical \(H\)-characters in the common normalized presentation of Proposition~\ref{calc:255ta} at \(T\).
\end{lemma}
\begin{proof}
We use the normalized low factors on \(P\) and one endpoint on its companion. There is a missing parity in the available variations when \(R/2>L\); it is supplied by the square in the denominator of the varying quartic argument.

We use identical \(f,\chi_E\) and put
\begin{equation*}
\fitmath{.987\linewidth}{t_A=v_E\Delta{\sf A}-\delta,\qquad
  t_B=v_E\Delta{\sf B}-\delta/2 ,}
\end{equation*}
where the difference is between the two compact affine polynomials. We claim
\begin{equation}\label{eq:calculation-212}
\fitmath{.86\linewidth}{t_A,\ t_B>R/2 .}
\end{equation}
Here \(R=u/2,\ j=(u+1)/2\). Throughout, equality of the two normalized low answers holds also in every odd tame tower of the construction. Indeed the two odd compact types of \(Y_P/\chi\) are identical. Power-basis alignment and norm lift of the transported principal action give equality of the normalized odd scalar quotients in all those towers as in Proposition~\ref{calc:255ut}. We use \eqref{eq:calculation-200} on each. This argument does not require compatibility of arithmetic quartic restriction along an arbitrary tame tower.

\proofstep{1}{Distances and displacements at a moved test}\hypertarget{proofstep:6488110}{}  We use scaled letters and the fixed normalizations above \(R/2\). Let \(w\) denote a change in the low inducing family, \(f_w=f-\varpi Q_w\). An additional inducing change of positive height \(p<L\) gives distance \(p\) from this test, whereas for \(L<p<D\) it gives distance \(2p-L\). Here distance means the pair Swan minus \(m\), by Mackey and the conjugate ratio of height \(L\). This holds from any centre in the family. If the distance \(s\) is positive and \(\le R/2\), the compact polynomial can be retained and the change is a label of height \(s\) there. If \(s>R/2\), the normalized displacements satisfy
\begin{equation}\label{eq:calculation-213}
\fitmath{.86\linewidth}{v_E(Q_{w'}-Q_w)=m-s .}
\end{equation}
For different ordinary groups this is \eqref{calc:270d}.
For a common group put \(d=\lfloor R/2\rfloor+1\),
\(\Delta Q=Q_{w'}-Q_w\) and \(v=v_{E_w}\Delta Q(z_w)\ge a\).
The normalized laws of \eqref{eq:calculation-196} agree from
grade \(d\). When the second label is read on the first field,
the change of the increment matrix cancels against its
ordinary correction. In fact the companion difference is
\(\varpi M_{\Delta Q}e_{12}\), and pairing its
\(\varpi^{-a}\)-multiple with \(M_x\) leaves exactly
\[
 \psi_{E_w}^\circ\left(
 \frac{\Delta Q(z_w)x}{\varpi^{a-1}z_w}\right)
                  \qquad (v_{E_w}x\ge d).
\]
In the correction the discarded products have relative orders
at least \(v+2d\) and \(2v+d\), both greater than \(m\).
The resulting height, when above \(R/2\), is \(m-v\). If it is at most \(R/2\) the same polynomial and the changed label are allowed. These facts work also at \(u=m\).

For \(p\ne L\) the possible leading digits in either assertion run through every residue. Representatives of distinct inducing digits give pairwise differences of the same distance by Mackey. In the first assertion this separates the label digits on grade \(s\), in the second the polynomial digits in \eqref{eq:calculation-213}; adding the unchanged test gives the full residue count. Another useful bound is that the linear part of the displacement in \eqref{eq:calculation-213} has order at least
\begin{equation}\label{eq:calculation-214}
\fitmath{.86\linewidth}{m-\max(p,R/2)-2 .}
\end{equation}
Indeed on ground increments of doubled order above \(R/2\) the normalized laws agree and the ratio of central characters is the restriction of the inducing change. The trace difference is therefore killed against all ground increments of doubled order \(>\max(p,R/2)\). The trace coefficient of the monic is exactly the linear coefficient in \eqref{eq:calculation-213} with its scaling restored; rounding costs at most two grades. These calculations use the ground determinants.

At any centre \(w\) vary by the first kind of change of distance \(s\le R/2\). The new compact label quotient \(\alpha\) satisfies
\begin{equation}\label{eq:calculation-215}
\fitmath{.86\linewidth}{\alpha\left(
     1+\frac{(\Delta{\sf A}+\Delta{\sf B}Q_w)(z_w)}
             {({\sf A}+{\sf B}Q_w-Q_w^2)(z_w)}
         \right)=1,}
\end{equation}
by \eqref{calc:262a}, using the first source in the denominator. Evaluation of affine polynomials in this display uses \(z_w=\varpi^a\gamma_w\). In particular the increment in \eqref{eq:calculation-215} has order at least \(\min(L,R/2)\) up to one grade, by the changes with \(p<L\) and ordinary character separation. One can also see this by counting: changes through any integral \(p_0< L,\ p_0\le R/2\) give all label changes through \(p_0\), by the injectivity, determinant and count in Proposition~\ref{calcs:F1.20}. This includes valuation and residue variations.

\proofstep{2}{Coefficient bounds from the close probe}\hypertarget{proofstep:6491494}{}  We first use \(w=0\) and then a centre obtained by an inducing change of height \(\lfloor D\rfloor\). At the latter centre write
\begin{equation*}
\fitmath{.987\linewidth}{s_0=2\lfloor D\rfloor-L,\quad c=R-s_0\in\{1/2,3/2\},
                   \qquad v_E Q_w=\delta/2+c .}
\end{equation*}
In particular its leading component is constant. The two probes give \(t_A,t_B\ge\min(L,R/2)\) in original units, by arbitrarily large scaling, subtracting the two numerators of \eqref{eq:calculation-215} via the affine valuation bounds. Equality with \(R/2\) is impossible by the quarter grades. This already gives \eqref{eq:calculation-212} if \(R/2<L\).

Suppose then \(R/2>L\) and \eqref{eq:calculation-212} fails. In scaled units take the close probe again. Its numerator divided by \({\sf A}(z_w)\) has a unique leading term of order
\(t=\min(t_A,t_B+c)<R/2\)
with increasing gap to \(R/2\). Indeed the two original weights are integral and strictly half-integral respectively, so their difference scales with increasing absolute size. If \(t_A=L\) the leading order is \(L\); we address this endpoint below. In all other cases \(t-L\) increases without bound.

If \(t>L\) is odd, take \(p=(t+L)/2\); the available changes give all leading characters at \(s=t\), contradicting \eqref{eq:calculation-215}. If \(t\) is even, the increment in \eqref{eq:calculation-215} agrees with a ground element of order \(t\) up to its first nonzero odd digit, at order \(t+2c\). This retains the entire ground component, including a possible digit at \(t+2\) when \(2c=3\). To check this, the two affine components of each fixed polynomial at its dominant weight have gaps increasing under scaling. The linear part of \(Q_w\) has increasing relative order by \eqref{eq:calculation-214}, since \(s_0-\lfloor D\rfloor\) tends to infinity. Consequently the leading numerator divided by \({\sf A}\) is ground through this precision when \(t\) is even: both dominant affine components use \(z_w\), which cancels. The term \({\sf B}Q_w/{\sf A}\) has increasing order, whereas \(Q_w^2/{\sf A}\) has order exactly \(2c\), odd. The inverse denominator produces the stated term, including its nonzero residue.

Now take \(s=t+2c,\ p=(s+L)/2\). These are allowed since \(2c\) is bounded, and \(p<t\) by the increasing gap. The label change kills the ground unit of order \(t\) by its central character. After removing that unit, \eqref{eq:calculation-215} is contradicted on the odd digit by varying the inducing digit. Thus the apparent absence of even distances above \(L\) does not lose any of these coefficients.

\proofstep{3}{The endpoint \(t_A=L\)}\hypertarget{proofstep:6494048}{}
Here \(L<R/2<a\). At the original centre the rank-two count
in Step~3 of Proposition~\ref{calcs:F1.20} gives all compact
label changes of height \(\le L\) from \(P,P'\), including
the two valuation choices. Only the count is used, which is
independent of \(u\). Thus \eqref{eq:calculation-215} at
zero holds for every such character, forcing \(t_A>L\).
This finishes \eqref{eq:calculation-212}.

Finally in the basis of \eqref{calc:254a} the two last-column changes have grades \(-u+2t_A,\ -u+2t_B\), respectively. By \eqref{eq:calculation-212} these are \(>-j\), so the two recursive characters coincide by \eqref{eq:calculation-85}. In particular the possible single arrow of Proposition~\ref{calcs:F5.1} has already been detected here through scaled measurements. The assertion concerns the recursive subgroup; the rest of the field character is addressed separately.
\end{proof}

\begin{proposition}[Field-label recovery and the fixed-pair inverse]\label{calcs:F1.29}\label{calc:255vd}
The fixed-pair correspondence Proposition~\ref{calc:255vb} is a bijection of the marked classes, including all their unramified translates.
\end{proposition}
\begin{proof}
In the following argument we can use just four changes of centre at a time. This avoids any assumption that the ordinary field of the test is the inducing field.

\proofstep{1}{Separation on the field}\hypertarget{proofstep:6495894}{}  Suppose the outputs are equal. By Lemma~\ref{calc:255vc}, Proposition~\ref{calc:255ta} present both compact classes with the same \(\beta\) and recursive label. Their field-label quotient \(\zeta\) is trivial on \(F^\times U_D^j\) (here \(D\) in a field subscript denotes the compact quartic field). In all the odd tame towers the norm lift of \(\zeta\) kills
\begin{equation}\label{eq:calculation-216}
\fitmath{.86\linewidth}{1-Q_w(b)/y,\qquad y=f(b)/\varpi ,}
\end{equation}
for every normalized low inducing change from \(P\), by \eqref{eq:calculation-200} or Proposition~\ref{calc:255l} and the same alignment argument as in Lemma~\ref{calcs:F1.28}. We use the tower lifts of the new common presentation; Proposition~\ref{calcs:F1.27} gives independence at the pair and hence the same odd type before lifting. At the original field one has \eqref{eq:calculation-216} also for the companion.

If \(\zeta\) is nontrivial on principal units let \(h_{\zeta}<j\) be its last nontrivial grade. Under odd tame scaling this grade scales exactly: the leading trace there is surjective and higher grades norm above it. We use the scaled letters \(h_{\zeta},B_0=u-2L=4b_{\rm ex}\), with \(b_{\rm ex}=D-L\) in the height notation. Choose the scaling so \(u\equiv3\bmod4\) and the residue field has at least four elements. Take ramification \(7^{\ell}\) and residue degree \(3\cdot7^{\ell}\)
as in Proposition~\ref{calc:255va}, with \(\ell\) arbitrarily large
of the required parity. Since \(7\equiv-1\pmod4\), the parity
selects the required congruence. There is no use of the fixed-pair bijection at the larger field or of Lemma~\ref{calc:255ve} in this separation argument. Equality downstairs gives the same odd compact type at \(Y_P/\chi\). Align its two ordinary polynomials and principal actions downstairs as in Proposition~\ref{calc:255un}, Proposition~\ref{calc:255ut}, then extend the aligned matrices. The principal actions are the same upstairs by the norm rule, including the ordinary correction under alignment by trace. Thus their normalized low scalar quotients agree upstairs on all low inducing changes by Proposition~\ref{calcs:F1.23}, regardless of their valuation extensions. This proves \eqref{eq:calculation-216} for the lifted quotient before proving injectivity here. On the last nontrivial grade the norm gives the residue trace times the odd ramification index in compatible bases, so this grade scales exactly. The later statement about actual Weil restrictions is separate. There are centres from \(P\) for which
\(X_w=Q_w(b)/y\)
has arbitrary leading digit at quartic grade 1, including the zero centre. Indeed the distance \((u-1)/2\) is odd and above \(L\) with increasing gap, so \eqref{eq:calculation-213} applies with \(p=((u-1)/2+L)/2\). For a perturbation at any of these centres of distance \(s>R/2\), the two factors in \eqref{eq:calculation-216} give
\begin{equation}\label{eq:calculation-217}
\fitmath{.86\linewidth}{1-\frac{\Delta Q(b)/y}{1-X_w},\qquad
                       v_D(\Delta Q(b)/y)=u-2s .}
\end{equation}
Whenever \(s<L\) or \(s>L\) is odd, the leading digit is arbitrary by Lemma~\ref{calcs:F1.28}. Here and below for \(s<L\) even distances are allowed too.

The two separation arguments in Step~3 of
Proposition~\ref{calcs:F1.20} now apply to \eqref{eq:calculation-217}.
We check the precise hypotheses. For \(h_\zeta>B_0\)
use the largest odd \(t\le h_\zeta\), so \(R/2<s=(u-t)/2<L\).
All nonzero differences of numerators have odd grade, since
the elements of \(F+Fb\) have even grade and \(v_D y=\delta\)
is odd. Thus the same two centres detect either parity.

For \(h_\zeta<B_0\) take the largest \(t\le h_\zeta\)
congruent to \(u-2\bmod4\). Then \(s=(u-t)/2>L\)
is odd, with \(s-p\) and \(s-R/2\) tending to infinity
for \(p=(s+L)/2\). By \eqref{eq:calculation-214} the
linear part of \(\Delta Q\) disappears through grade
\(t+3\) after division by \(y\). Thus the common directions
for the four-centre calculation are
\[
 V=\pi^{(t+\delta)/4}/y,\qquad
 U=\pi^{(1+\delta)/4}/y .
\]
Both exponents are integral by the chosen congruence,
and the same bound applies to the centres. The four moments
therefore detect grade \(h_\zeta\).

Finally \(h_\zeta=B_0\) implies \(L>R/2\). At the original
field the endpoint count in Step~3 of
Proposition~\ref{calcs:F1.20} gives the whole ball through
\(L\), also when \(L\ge a\). Every displacement of order
\(m-L\) can be used with the normalized law
\eqref{eq:calculation-313}, since \(m-L>\delta/2\).
This supplies every grade-\(B_0\) digit in
\eqref{eq:calculation-216}. Thus \(\zeta\) is trivial on the principal group in every case. Residue units are ground units. The marked value fixes \(\zeta\) at \(g(\beta)\) of odd valuation, so the full character is trivial. This proves injection.

\proofstep{2}{Cardinality and exhaustion}\hypertarget{proofstep:6502160}{}  Modulo unramified translates, at fixed \(T,u\) the compact side has exactly
\begin{equation*}
\fitmath{.86\linewidth}{(q_0-1)^2 q_0^{2(j-1)} .}
\end{equation*}
For the lower bound take \eqref{calc:254a} with \({\sf A}\) of order \(\delta\) through the next \(\lfloor(j-1)/2\rfloor\) digits inclusive, and \({\sf B}\) beginning at \(\nu+1\) through \(\nu+\lfloor j/2\rfloor\). These are \((q_0-1)q_0^{j-1}\) choices and every one gives actual recursive data. Distinct choices cannot yield unramified translates: the comparison in Proposition~\ref{calcs:F5.1} for the same class, after absorbing the translate in the field label, forces matrix difference of grade \(\ge1-j\), exactly excluding a difference in the indicated digits by the two last-column grades. At each choice the full field label extending \eqref{calc:255a} has \((q_0-1)q_0^{j-1}\) possibilities modulo unramified twist, distinguished by the centre and Proposition~\ref{calcs:E4.2}.

For the arithmetic upper bound \eqref{eq:calculation-193} we have \(D/2<L,\ 0<b_{\rm ex}<i,\ v_P2\ge i\), so the test \(l=L-c\) of \eqref{eq:calculation-192} is positive. In counting the labels retain the exact affine substitution there. The gain \(4i>B_0\) separates its first displacement from the coefficient changes even when \(4i\le\lfloor 2D\rfloor\). The count there has \(h=\lfloor R\rfloor=j-1\). Thus the lower bound is attained on both sides by injection. The free unramified orbits follow from the determinant and the odd marked Swan. This gives a two-sided inverse over the specified pair. Other individual factors are still only known in pairs as in Proposition~\ref{calcs:F1.26}.
\end{proof}

\begin{lemma}[Tame compatibility of fixed-pair maps]\label{calcs:F1.30}\label{calc:255ve}
In Propositions~\ref{calc:255ut} and~\ref{calc:255vd}, one may take arbitrarily large odd Galois tame scalings on which the compact lifts in the proofs correspond to actual restrictions of the ground Weil inputs. This holds simultaneously at any finite list of marks and ground classes.
\end{lemma}
\begin{proof}
\proofstep{1}{Choice of tame towers}\hypertarget{proofstep:6504046}{}  Use Lemma~\ref{lem:odd-large-tower} with residue prime
\(f>\max(J(4),q^{24},5)\), where \(q=|k_F|\), and ramification
prime \(r\) such that \(q\) has order \(f\) modulo \(r\).
These towers satisfy the hypotheses of Lemma~\ref{calcs:F5.3}. We also allow just the unramified step. We will use this compatibility at composita.

\proofstep{2}{Restriction of odd quartics}\hypertarget{proofstep:6504460}{}  Over a ramified quadratic inducing field, the tame tower
has the same degree \(M\), prime to \(q^2-1\), and still has
cyclic odd steps. We explain why the genuine restriction
property follows from Proposition~\ref{calcs:D6.1} even for
the unramified step alone. The odd quartic restriction is
irreducible on wild inertia. Its compact match upstairs is
invariant by uniqueness in that proposition. Descend this
compact class with the prescribed centre by step~(1) of
its proof, using only ordinary transport and the two cyclic
descents. In particular the upstairs class is the embedded
norm lift of the descended class.

Step~(2) of the same proof gives the compact \(M\)-th powers
for this lift at all embedded scalar and quadratic tests.
These formulas need only the ordinary comparison, the
rank-two lift of Proposition~\ref{prop:tamelabel} and the
odd degrees. The lower bound on the scaled Swan in step~(1)
was needed to construct a match at an auxiliary field.
Here the match upstairs is already given by
Proposition~\ref{calcs:D6.1}. The conductor and determinant
conditions hold by unequal slopes and the prescribed centre.
Lemma~\ref{lem:one-tower} and local converse therefore
identify the descended class with the original compact
quartic, also when \(q=2\).

\proofstep{3}{Norm lifts at both marks}\hypertarget{proofstep:6504905}{}  For \(u<m\) lift the relative quadratic \(\rho\) of
\eqref{calc:269b} by restriction. The lifted ordinary field is
the compositum and its label is the norm pullback by
Proposition~\ref{prop:tamelabel}, since the odd Galois permutation
has trivial sign. In the scaled companion \(z\) and \(f'(z)\)
acquire the same factor, so \(\psi_E^\circ\) lifts by trace.
In particular the two factors in
\(\omega_\rho(\gamma)^{-1}w_E(\rho,\psi_E^\circ)\)
both take their degree powers, by the determinant and the
positive-slope calculation at the start of Lemma~\ref{calcs:F5.3}.
This is the marked value by Proposition~\ref{calcs:E2.6}.
For \(u\ge m\) use the forward lift of Proposition~\ref{calc:255tb}.

Over each inducing field use the compatible adjoints of
Proposition~\ref{calc:255um} in the lower range and the ordinary
polynomial of Proposition~\ref{calcs:F1.22} in the upper range.
For the additional probes take the compositum with the towers
used in the generation argument, still Galois of odd degree.
The norm rules of Propositions~\ref{calcs:F1.14} and~\ref{calc:255ux}
therefore identify the principal labels. Indeed one may generate
a fixed unit after further enlargement, evaluate by the same
relation there and recover its value by the unique odd root on
the two-primary group. The residue prescription also commutes
with norm by transitivity. The odd compact lift and the new
construction can thus differ only by an unramified twist.
In the scaled letters its value has fourth power one by the
determinant. It also has \((4D+4i)\)-th power one by the
marked value, since the raw trace character on \(P\) has
conductor ideal \(\pp_P^{-i}\) and the odd Swan is \(4D\).
These exponents are coprime.

It follows by the odd assertion just proved that the restriction of the original parameter and the construction over the enlarged ground field agree on each of the two enlarged inducing fields. They are therefore equal by the free action on extensions in Proposition~\ref{calc:255ur}. The companion is still the unramified companion since the residue degree is odd. This proves the assertion using only the fixed-pair comparison.
\end{proof}

\section{Projective marks and changes of the inducing field}\label{app:F2}\runningguide{Part \thepart\quad\S\thesection\qquad Projective marks and changes of the inducing field}

We start with the induced cases of
Propositions~\ref{calcs:F1.20} and~\ref{calcs:F1.29}.
For a least-break presentation of a minimizing \(T_a\) over
\(P_a\), with \(2L_a=2(m-2i_a)<u\), write \(I_a\) for
the map from compact to Weil classes at this pair of fields
and \(F_a\) for its inverse. Keep the centre or determinant
fixed. By \eqref{eq:ball}, a second mark \(T_b\) minimizes
on either side exactly when \(2S(T_a,T_b)\le 2m+u\).
For two such presentations satisfying this inequality,
the marked sets therefore coincide. For a common
Weil class \(Y\) put \(\Pi_a=F_a(Y)\). Comparing
\(I_1(\Pi_2)\) with \(I_2(\Pi_2)=Y=I_1(\Pi_1)\) reduces
a question about the two compact inverses to a comparison
at one compact input. This uses the inverse identities at
each inducing pair separately.

\subsection{Tame extensions and scalar separation}

\begin{lemma}[Simultaneous tame degree conditions]\label{calcs:F2.1}
For any finite list of dyadic base fields and finite set of excluded primes, the odd tame towers used in Proposition~\ref{calc:255va}, Proposition~\ref{calc:255vf} and Lemma~\ref{calc:255ve} can be chosen with arbitrarily large residue degree, the required genuine-restriction property, and two relatively prime comparison degrees. The ramification index may satisfy any required lower
bound and either odd residue class modulo four. The residue
degree can then be increased to meet the precision requirements
at that scale.
\end{lemma}
\begin{proof}
Whenever Proposition~\ref{calc:255va} or Proposition~\ref{calc:255vf} needs two relatively prime degrees and Lemma~\ref{calc:255ve} also needs genuine restriction, the following choice works throughout. It avoids any assumption that \(7\) or \(31\) is prime to the order of the given multiplicative residue group. Fix the finite list of dyadic base fields and any finite set of primes to avoid, including those dividing any \(q_a^2-1\), with \(q_a=2^{d_a}\) their residue sizes. Take an odd prime \(f\) larger than all those primes and all \(d_a\), and arbitrarily large subject to the other lower bounds in Lemma~\ref{calcs:F1.30}. Since \(2^f-1\equiv3\bmod4\), some prime factor \(r\) is \(3\bmod4\). Its order for \(2\) is exactly \(f\), hence \(r>f\) and the order of every \(q_a\) modulo \(r\) is exactly \(f\). Thus unramified degree \(f\) and ramification index \(r\) give the Galois tower of Lemma~\ref{calcs:F1.30}. If the scaling must preserve \(4D\bmod4\), use two such choices with disjoint primes and take their compositum. For the second choice include the fields of the first
tower in the list, imposing again the size bounds of
Lemma~\ref{calcs:F1.30} over each of them. The compositum is Galois with the product ramification and residue degrees by coprimality. If it must reverse \(4D\bmod4\), use one choice. In Proposition~\ref{calcs:F2.2} the two \(4D_a\) agree modulo four. This fixes the ramification. Compute the finite precisions
and their residue size bounds on this scale. We may now append
an unramified extension of arbitrarily large odd prime degree,
again satisfying Lemma~\ref{calcs:F1.30} over the resulting fields
and avoiding all primes used or excluded so far. This leaves the
ramification index, the precision bounds and the congruences
unchanged. Repeat the whole construction excluding every
prime of the first total degree to obtain the second. When a
presentation requires a preliminary cubic, apply the construction
over that field, with its scaled invariants. Coprimality is
relative to that field and does not remove the cubic.
\end{proof}

\begin{proposition}[Scalar profiles on mixed biquadratic composita]\label{calcs:F2.2}\label{calc:255vf}
Fix \(\Pi\) with \(m>4e_F\), and choose two least-break induced minimizing marks \(T_a=\Ind_{P_a/F}\chi_a\) with \(2(m-2i_a)<u<2m\), to which Proposition~\ref{calc:255ut} or Proposition~\ref{calc:255vd} applies. Suppose their pairs of inducing fields are distinct, and write \(Y^{(a)}\) for the resulting arithmetic outputs. For every line \(\theta\) on the totally ramified biquadratic compositum \(B=P_1P_2\),
\begin{equation}\label{eq:calculation-219}
\fitmath{.86\linewidth}{{\displaystyle
 w_B(Y^{(1)}|_{W_B}\,\theta^{-1})
          = w_B(Y^{(2)}|_{W_B}\,\theta^{-1}).}}
\end{equation}
This includes lines descending to neither quadratic field. The same equality holds after the tame scalings of Lemma~\ref{calc:255ve}. Equality of these scalar profiles alone does not identify the restricted representations; the relevant Swan conductor over \(B\) is even.
\end{proposition}
\begin{proof}
\proofstep{1}{Mixed probes and common thresholds}\hypertarget{proofstep:6509609}{}  We compare the two scalar profiles by simultaneously specializing the two split comparisons obtained from \eqref{eq:calculation-178} or \eqref{eq:calculation-179} in the corresponding range of \(u\). We need only the mixed scalar comparisons. No alignment
of either the quartic coefficients or the field labels is assumed.
For a line of height \(H>j_a\) on \(B\), where \(j_a\) is
the break of \(B/P_a\), induction to \(P_a\) has depth
\((H+j_a)/2\) on every constituent. For \(H\le j_a\) all
constituent depths are at most \(j_a\).

\proofstep{2}{The two thresholds coincide}\hypertarget{proofstep:6513944}{}  Put \(i_a=\Sw\kappa_a,\ i_3=\Sw(\kappa_1\kappa_2)\), \(j_a=i_1+i_2+i_3-2i_a\), the break of \(B/P_a\). Put \(L_a=m-2i_a,\ D_a=(R+L_a)/2,\ R=u/2\). Then
\(2D_a-j_a=m+R-i_1-i_2-i_3=H_B .\)
We have \(j_a<D_a\), since \(i_1,i_2,i_3\le m/3\) and \(\delta/4<i_a\), giving \(i_{3-a}+i_3<m-\delta/4\). By Mackey and the bound \(m+R\) on the test pair Swan,
\(\Sw_B(\chi_{1,B}/\chi_{2,B})\le H_B ,\)
where the subscripts indicate restriction. Indeed this pair tensor is induced from the single line over \(B\), and induction adds the three breaks (the same upper bound follows at height zero). The quantity \(H_B\) is strictly half-integral. Thus the two differences \(\theta/\chi_{a,B}\) have heights on the same side of it. Put
\(S_a=\Ind_{B/P_a}(\theta/\chi_{a,B}).\)
By the quadratic upper numbering rule their depths are both below the respective \(D_a\), or both above. In the lower case a split input can have two different heights below \(D_a\); in the higher case both are equal. We apply the scalar formulas factorwise in the split case.

\proofstep{3}{Normalizing the two split comparisons}\hypertarget{proofstep:6515077}{}  For each \(a\) take the arithmetic expression in \eqref{eq:calculation-178} or \eqref{eq:calculation-179} of rank \(c=2\) over \(P_a\), with its determinant discrepancy one, and use Proposition~\ref{calc:255va}'s relative determinant convention also below \(m\), where it agrees by \eqref{calc:258a}. The normalizing factors in the lower and higher cases are, respectively,
\begin{equation}\label{eq:calculation-220}
\fitmath{.86\linewidth}{J_\Pi(T_a)^2,\qquad
 w_B(T_a|_{W_B}\,\theta^{-1})^2.}
\end{equation}
The result is precisely the corresponding side of \eqref{eq:calculation-219}. This follows from the odd quartic formula at \(S_a\) and induction: the quartic induction constant has fourth power one, and the reference quadratic constant occurs squared after its second power. For the lower normalization use \eqref{calc:253d}; for the higher one use \((T_a)|_{W_{P_a}}/\chi_a=1+\eta_a^{-1}\). All reference character computations are on actual rank-two or rank-one inputs. The conductors at the two sides agree by the break calculation, including after a change of additive normalization since the determinants agree.

Now replace \(\Pi\) in this calculation by one common sum of two genuine quadratic sources on the punctured trace disc, using their true parameters instead of either \(Y^{(a)}\). At both \(P_a\)'s form the two shifted quadratic restrictions as in Lemma~\ref{calc:255ul}, Proposition~\ref{calc:255uw}. With the same restoration \eqref{eq:calculation-220} for the split sources the two expressions agree exactly, both being the product on \(B\). This is the only arithmetic starting equality on the disc. No formula for a quartic-by-quartic local correspondence is needed.

\proofstep{4}{A common split deformation}\hypertarget{proofstep:6516870}{}  Fix \(\theta\) before enlarging the field. Take the towers
of Lemma~\ref{calcs:F2.1} with the simultaneous restriction
property of Lemma~\ref{calcs:F1.30}, and lift \(\theta\) by norm.
Choose the ramification so both scaled \(D_a=k_a-1/4\),
since the original \(D_a\) differ by an integer. The strict
gaps in step~(2) scale by the ramification index. Thus each
testing depth is on the required side of both split depths
\((L_a+S_j)/2\), where \(S_1=R+1/2=2r+1,\ S_2=R-1/2=2r\) are now
the two split heights, distinct from the testing representations.
Work at one such scale at a time.

For \(u<m\) take the common \(E,\gamma\) of \eqref{calc:263a}.
Write \(T_2=T_\alpha\) at the first mark, and let \(X\) be
the ordinary coefficient of \(\alpha\). Its height is below
\(S_2\) by an increasing margin. In the deformation of
Lemma~\ref{calcs:F1.12} replace \(Y\) by \(Y-X\) at the
second mark. The trace and norm there are
\[
 p_t-2X,\qquad n-p_t X+X^2 .
\]
The last two summands of the norm have higher order than
\(n\), even for \(v_E p_t=-S_1\). At zero this is the inverse
twist of the relative parameter in \eqref{calc:269b}.
At the split points the same sources now have data
\(g_j-X,\alpha_j/\alpha\). Indeed both ordinary prescriptions
start on \(U_E^{r+1}\), and division by \(\alpha\) transports
one prescription to the other bijectively. The ratio of
marked values uses \eqref{eq:calculation-180} at \(X\).
The second list of low ratios uses the translated variable,
with the fixed twist acting on its norm to \(E\).

For \(u\ge m\) use Proposition~\ref{calc:255ta} and
Lemma~\ref{calc:255uu} to normalize the second mark at the
same quartic. Write \(2\nu+1=2m-u\). As in the proof of
\eqref{eq:calculation-210}, the displacement \(Q\) satisfies
\(v_E Q\ge\nu+1+c_0\) with \(c_0\) increasing, and the
normalized laws agree from grade \(r\). We check the boundary
\(u=m\) in Step~7. In the deformation of
Lemma~\ref{calcs:E2.10} put \(f'=f-\varpi Q\) and
\(b_y'=b_y-Q(b)\). Divide in the polynomial variable before
evaluating at \(b\), writing
\[
 {\sf A}+{\sf B}_t Q-Q^2={\sf A}'+d_t f',
 \qquad \deg {\sf A}'<2 .
\]
Then
\[
 (b_y')^2={\sf A}'(b)+
     ({\sf B}_t-2Q+\varpi d_t)(b)b_y' .
\]
Here \(d_t\) is a scalar. The two correction products have
orders at least \(2\nu+1+c_0\) and \(2\nu+2+2c_0\) at
the new quadratic root. These bounds also hold on their
quadratic coefficients after multiplication by \(\varpi\),
since each linear coefficient loses at most one in
\(E\)-order. Thus the constant has its fixed leading digit
and the trace correction has order \(>\nu\).
The split fields are unchanged, with displacements \(Q_j-Q\)
of orders \(\nu,\nu+1\). Under the affine identifications
the prescribed normalized values on each source from grade
\(r+1\) agree by transitivity. Its extensions can therefore
be varied independently of those on the other source,
simultaneously for both marks. The marked ratio uses
\eqref{eq:calculation-210}, including the angular cancellation.

\proofstep{5}{Four probes at each mark}\hypertarget{proofstep:6519609}{}
We give one interpolation argument allowing the norm just
computed to vary. Work separately over \(P=P_a\), writing
\(D=D_a=k-1/4\), \(L=L_a\). Let \(M\) be the actual monic
at zero and \(M_*\) the product monic of the two shifted
restrictions at a split point. Put \(h_0=k-3>L\).
At four \(w\)'s of height \(h_0\) with distinct leading
digits, take the shallow argument divided by \(s^4\).
Below \(m\) this is \(\mathcal W(x_w)/s^4\) in
\eqref{eq:calculation-170}, and otherwise it is \(B_t(w)\)
in \eqref{eq:calculation-199}. Use the data at the mark
in question. The arguments are regular to the required
precision. In the first case \(x_w\) has fixed odd order
\(-2m-u\) and fixed leading digit, so the adjoint in
\eqref{eq:calculation-162} uses the fixed lattice above
\(A/2\) as in Step~3 of Proposition~\ref{calcs:F1.13}.
In the second case the probe has displacement of order
at least \(\nu+2\), since \(2h_0-L=S_1-6\), and the
constant of the quartic equation remains uniquely leading
in \eqref{eq:calculation-198}. The same fixed-lattice
calculation applies. Neither calculation extracts a split root.

At nonzero parameters the four values agree with \(M_*(w)\)
through relative order \(h_0/2\) for \emph{every} allowed
pair of labels. At zero they agree with \(M(w)\) to this
precision by \eqref{eq:calculation-166} or
\eqref{eq:calculation-197}. Interpolate after subtracting
\(w^4\), restore the monic term, and add the fixed coefficient
difference at zero so that \(M_0=M\). This correction preserves
the four congruences. For \(M_*-M_t=\sum_{i=0}^3 b_i W^i\)
the unit Vandermonde gives
\[
 v_P b_i+(4-i)D>h_0/2-i(D-h_0)>D/2-15 .
\]
In particular \(M_t\) is independent of the split labels,
its constant has order \(-4D\), and its roots have heights
in \([D-1/4,D+1/4]\). Indeed the two endpoint bounds
follow by dominance of the leading and constant terms
outside this interval. The weak estimate suffices even for
the varying low arguments below. At height \(h\) with
\(D-h>30\) the evaluation error has relative order
\(>h/2\). Thus \eqref{eq:calculation-170} still gives
the ordinary quotient of Step~6 of
Proposition~\ref{calcs:F1.13} there. In the recursive case
use the regular low evaluations of
Proposition~\ref{calcs:F1.23}.

\proofstep{6}{Eliminating both arithmetic principal arguments}\hypertarget{proofstep:6522286}{}
We can solve for four low pairs directly, even at zero.
Take \(h\) integral, \(g=D-h\) increasing arbitrarily slowly
compared with every strict scaled gap, and let \(\pi\) be a
uniformizer of \(P\). Put
\[
 T=\pi^{-h}/W,\qquad
 N_t(T)=T^4 M_t(\pi^{-h}/T)/M_t(0),\qquad
 \mathcal A_t=\OO_P[T]/(N_t).
\]
The monic reduces to \(T^4\), its constant has order \(4g\),
and \(T^{-1}\in\pi^{-4g}\mathcal A_t\).
Let \(H=H_P(\pi^{-h}/T)\) from
\eqref{eq:calculation-178} or \eqref{eq:calculation-179},
multiplying over any split test. Then
\((H-1)/T\in\pi\mathcal A_t\). For a lower coefficient
\(C\) the factor is \(1-\pi^h C T\), with \(\pi^h C\)
of increasing positive order. In the upper case the
coefficient \(\pi^{-h}/C\) has order exceeding \(12g\)
for large dilation, and at most three inverse powers of
\(T\) occur after division. These estimates apply to the
norm coefficients by taking the products over conjugates.

With units \(u_j\) of distinct residues solve
\[
 \frac{H R_y-1}{T}=0,\qquad
 R_y=\prod_{j=1}^4\frac{1-(u_j+y_j)T}{1-u_j T},
 \qquad y_j\in\pp_P ,
\]
in the order, using \(H(R_y-1)/T+(H-1)/T\) to evaluate
the left side. The denominators are units. Modulo \(\pi\)
the derivative columns are
\(-(1,\bar u_j,\bar u_j^2,\bar u_j^3)^{\mathsf t}\).
Hence the solutions have regular successive digits at
every parameter. The two systems use separate orders
and unknowns. Their data involve no free source character.
The four pairs are the low factors at
\(\pi^{-h}(u_j+y_j)\) and \(\pi^{-h}u_j\) with opposite
exponents. Use their ordinary test laws above \(h/2\).
Their compact heights are at most \(2h-L=R-2g\), so
the required compact gaps also increase. At zero the
pairs need not cancel each other. Each low identity there
is already proved at its own mark and can be divided out.

For precision, \(T^2(HR_y-1)\prod_j(1-u_j T)\) is an
integral polynomial divisible by \(N_t\), with integral
quotient by monic division. At a true split root \(W_*\)
write \(T_*=\pi^{-h}/W_*\). Its order is \(g\pm1/4\).
By Step~5,
\[
 v_P N_t(T_*)=
 v_P\big(T_*^4(M_t-M_*)(W_*)/M_t(0)\big)
       \ \ge\ 4g+D/2-17 .
\]
Consequently \(HR_y-1\) there has order at least
\(D/2+2g-18\), inside both ordinary groups. On the
boundaries of \eqref{eq:calculation-173} its weight is at
least \(g-1\), while \((M_*-M_t)/M_t\) has weight at
least \(D/2-25\). The quadratic error thus has weight
at least \(g-52>0\). The integration-by-parts term
containing \(HR_y-1\) has zero annular residue by the
exact divisibility just proved. Equation~\eqref{eq:calculation-182}
now removes the monic displacement at each mark, including
its infinity term in the upper case. The lower endpoint
is a scalar times a principal unit even for an unramified
quadratic test. No descent of the testing line is required.

In the low case combine the quotient of the two lower reference factors in \eqref{eq:calculation-220} with the two lists of auxiliary factors. In the high case the only further variable actions come from the two relative determinants at \(N_{P_a/F} a_C\) of \eqref{eq:calculation-179}; they are the common source action on ground elements divided by the respective fixed mark determinant squares. Consequently in either case there is just one total variable compact argument in the quotient. For \(u<m\) this is an argument for \(\alpha_1\boxtimes\alpha_2\) in the initial \(Y^2-p_tY+n\) algebra, using the fixed translation \(Y-X\) for the second list and retaining its fixed twisting character. For \(m\le u<2m\) it is an argument for \(\Lambda_*\) in the moving four-coordinate algebra. Only now vary the two source labels. Each can be multiplied by
every character trivial on \(U^{r+1}\), independently of
the other. Thus the total argument \(U\) on each factor
lies in \(U^{r+1}\). Below \(m\) write \(U-1=a+bY\).
Subtracting the two evaluations gives
\[
 v_E b\ge r+1+S_1,\qquad v_E a\ge r+1 ,
\]
since \(v_E(g_1-g_2)=-S_1\). At zero this implies
\(v_E b-R\ge r+3/2\), so the ordinary trace suffices.
For \(u\ge m\) write \(U-1=x_0(b)+x_1(b)b_y\).
The second summand has orders differing by one on the
two factors, the first has equal orders. Hence
\(v_E x_0,v_E x_1+\nu\ge r+1\) as in
\eqref{eq:calculation-202}. Use the full action
\eqref{eq:calculation-88} at the initial mark, including
its recursive correction. Both sets of bounds pass to
zero by the regularity proved in Step~7. In the lower calculation the fixed twisting character on the shifted factors, when combined, uses their norm back to the quadratic mark field, a regular argument with fixed leading digit. All other evaluations have just the regularity proved in Proposition~\ref{calcs:F1.15}, Proposition~\ref{calcs:F1.26}; in particular the high reference in \eqref{eq:calculation-220} is fixed and has the power rule by positive slopes.

Specialize the whole equality by trace orthogonality as
in Proposition~\ref{calcs:F1.15}, treating the fixed constants
as in step~(7) below. Undo both sets of low ratios at zero.
We check that the compact input upstairs is common. Below \(m\), use the same
ordinary group at both marks by \eqref{calc:263a}. A change
of test label by \(\alpha\) changes the relative parameter
by the inverse twist. The test-label ratio lifts by norm,
so this commutes with actual restriction. At and above \(m\)
the two changes of normalization commute with the lift by
Proposition~\ref{calcs:F5.2} and Lemma~\ref{calcs:F5.3}.
Thus Lemma~\ref{calcs:F1.30} gives the two actual arithmetic
restrictions at this one compact class.

\proofstep{7}{Split comparison and line descent}\hypertarget{proofstep:6525341}{}  We use the signed rank-two formulas in \eqref{calc:268b}, \eqref{calc:270d}, \eqref{calc:270e}, Proposition~\ref{calc:303b} and the translation formula
\eqref{eq:calculation-315} in the proof of
Proposition~\ref{calc:255tc}. For a scalar shift of height
at most \(d\) on a test of depth \(t\), the proof of this
formula uses only \(t>d\), as in step~(1) of
Proposition~\ref{calcs:F1.15}. The following details apply to Lemma~\ref{calcs:F1.12}, Proposition~\ref{calcs:F1.15}, Lemma~\ref{calcs:E2.10}--Proposition~\ref{calcs:F1.23}, Proposition~\ref{calcs:F1.26} as well. On the punctured parameter set the source on the compact side is the \emph{pair of actual quadratic representations}. For each one the induced test gives
\(\Sw_P(Z_j)=m+S_j-2i=L+S_j .\)
If the restriction has two lines, unequal heights after division by \(\chi\) would have maximum at most \(L\) by conjugating back and using the height of \(\chi/\chi^\sigma\). This contradicts \(S_j>L\). Both factors therefore have the claimed pure depths, including the integral depth. In either range of \(u\) the two quadratic induction constants multiply to the fourth power of one quadratic constant. A split testing input below \(D\) is treated one line at a time, even if their heights differ. For two lines above \(D\) the heights are equal. With the lower reference divided out, each of the two sources contributes \(-2w\) inside \(\psi_P^\circ\), the two line evaluations of the test multiply to the evaluation at \(s^4M_*(w)\), and the two source actions are inverse. This gives the arithmetic side of \eqref{eq:calculation-200}, or of \eqref{eq:calculation-169} after rearranging. For a quadratic test use the norm in the test algebra in place of a line evaluation. In \eqref{eq:calculation-179} the same operation on the two copies of \(1+\eta^{-1}\) gives precisely the square of \(C(C+H)\) and the indicated negative second power of \(\eta\). No determination of a sign by squaring is involved.

For \(u<m\) a change of height \(h\) with \(L\le h<D_2\) gives a label of height at most \(2h-L<S_2\), so the two central signs cancel and the line formula at the dual change gives exactly the phases \(-2X\) and the argument \(\gamma^2(g_1-X)(g_2-X)\). At \(u\ge m\) the extra issue is the even distance \(S_2=2r\). In \eqref{eq:calculation-89} write \(H_*=\varpi e_{12}\). The trace of \((\gamma_i-\gamma_j)M_i(x_i)\) is the trace of \(-\varpi^{-a}Q(Z_i)H_*M_i(x_i)\), giving \(-cx_i\) by \eqref{calc:254b}'s last-column pairing. Terms beyond the displayed quadratic in \eqref{eq:calculation-90} have grade at least \(v+3r-m=r>0\). On translating the test with displacement of grade at least \(\nu+2\), the change of the quadratic term gains at least one grade, since \(2r+\nu+1=m\). The normalized values at \(r\) on the test side are identical. At \(u=m\), \(2r=a-1\) and \eqref{eq:calculation-196} cannot be invoked directly at \(r\). In the common group the character ratio kills grade \(2r\) by the strict height gap, so it is additive on this lattice. A companion correction of grade \(m-\operatorname{ht}(\text{ratio})>a\) realizes that ratio by the same trace duality, with the zero correction for a trivial principal ratio. This checks the boundary. For distance \(S'>S_1\) even, with \(S'-S_1\) increasing, the middle grade is above \(r+1\) and the changes of grade \(\nu\) or higher also leave the quadratic term unchanged. This proves the angular cancellations individually before multiplying the monic evaluations.

For regularity at \(u\ge m\) use the filtration of Proposition~\ref{calcs:F1.23} with weight \(\nu\) for \(b_y\). Inversion of \(b_y\) costs at most \(\nu+1\), since \({\sf A}\) has order \(2\nu+1\) and \(b_y-{\sf B}\) has weight at least \(\nu\). Thus a displacement of grade \(\nu+1+c\) gives an increment of weight at least \(c\). In the quadratic chart for \(u<m\) one can use weight \(-S_1\) for \(Y\), so \(Y^{-1}=(p-Y)/n\) has weight at least \(S_2\). This gives the same positive gain for every low ratio. All powers including inverse powers of such ratios have regular digits by truncated geometric series. High polynomial factors require only division by their fixed leading coefficients after the scalar normalization in Proposition~\ref{calcs:F1.26}. In \eqref{eq:calculation-88} the two projected increments have error at least \(r+1+\nu\) relative to the affine expressions in the sense of additive order. The norm error and the trace denominator correction both have order at least \(2r+2+\nu=m+1\). This explains why that expression extends at zero after joint variation of the two labels. These assertions use only the common filtered basis, and remain valid after the second change of coordinates just proved.

For a line \(\theta\) on \(B\) one need not extend the argument on the order of the constants in Proposition~\ref{calcs:F1.15} to a test that does not descend. We use both relatively prime degrees for either range of \(u\), chosen as in Lemma~\ref{calcs:F2.1}. Indeed at a fixed scale the constants left after extracting the fixed leading terms have their ordinary degree power under further unramified extension. For the restored low quotient use the two marked values by \eqref{calc:268b} or \eqref{calc:262a} and the marked power rule. For the high quotient use the true line factors over \(B\), squared. The changes from \(\chi_{a,B}\) have height \(>H_B\), while the conjugate ratio has height \(<H_B\) by \(j_a<D_a,\ L_a<D_a\) and the quadratic restriction rule. In particular all those line factors have positive Swan and the odd unramified power rule. Test determinants use the genuine determinant of \(S_a\), including the quadratic induction character. For a ground \(x\), for example,
\begin{equation*}
\fitmath{.987\linewidth}{(\det S_a)(x)=\kappa_{B/P_a}(x)\theta(x)\chi_a(x)^{-2}
                     =\theta(x)(\det T_a)(x)^{-2}}
\end{equation*}
because \(\kappa_{B/P_a}(x)=\kappa_{3-a}(x^2)=1\). No factorization of \(\theta\) through a norm is being used.

At fixed scale all varying phases after elimination have order dividing a fixed power of two, independent of the unramified degree. If \(c\) is the product of the fixed constants, equality on the punctured parameter set forces \(c^{n2^b}=1\) for every sufficiently large odd unramified degree \(n\) for a fixed \(b\). Their gcd is one. Equivalently one can keep \(c^n\) as a constant in the cofinite Fourier argument of Lemma~\ref{calcs:F1.21}. Hence specialization is valid at this scale.
Choose any preliminary residue enlargement separately in
each tower of Lemma~\ref{calcs:F2.1}, since the probes need
only sufficiently many distinct nonzero residues.

For descent put \(Z_a=Y^{(a)}|_{W_{P_a}}\chi_a^{-1}\).
It has break \(D_a>j_a\) by \eqref{calc:253c}, hence its
restriction to \(B\) has the single break \(H_B=2D_a-j_a\).
Since \(H_B\) is strictly half-integral, twisting by
\(\chi_{a,B}/\theta\) gives a single positive break, the
larger of \(H_B\) and the height of the twisting line.
Thus the positive-slope power rule in the proof of
Lemma~\ref{calcs:F5.3} applies to both sides of
\eqref{eq:calculation-219}. The degrees over \(B\) equal the
total tower degrees by coprimality with four. After cancellation
of the auxiliary factors the quotient of the ground roots
therefore has two relatively prime powers equal to one.

Finally, over any given enlargement of Lemma~\ref{calcs:F1.30}
take the two restricted outputs at the common lifted input.
Fix an arbitrary line on the enlarged biquadratic field and
repeat the argument with two further towers of relatively
prime degrees over this new base. This proves the assertion
for all its lines, since the dilations can be chosen after
the line is specified.
\end{proof}

\begin{lemma}[Separation supplied by the mixed scalar profiles]\label{calcs:F2.3}\label{calc:255vg}
Assume \(2L<u<m,\ m>4e_F\), with the marked induced data of Proposition~\ref{calc:255ut}. Take any other pair of fields as in Proposition~\ref{calc:255vf}. Write \(P=P_1,\ B=P_1P_2,\ j=\Sw(\kappa_1\kappa_2)>0\); here \(j\) denotes a break. By \eqref{calc:306l} the two inducing breaks are \(i\), \(j\) is the break of \(B/P\), and
\begin{equation*}
\fitmath{.987\linewidth}{0<j<2b,\qquad 4b=u-2L,\qquad
             4b<L,\qquad D=L+b>5j/2 .}
\end{equation*}
Indeed \(L\ge i\) and \(u<m=L+2i\). Compare the two odd quartics over \(P\)
\(Z_a=Y^{(a)}|_{W_P}/\chi_1 .\)
Both have the same odd Swan \(4D\) by the common minimizing locus. Their compact types can be read at one identical coefficient \(G\), and the quotient \(\zeta\) of their field labels on \(K=P[G]\) satisfies
\begin{equation}\label{eq:calculation-221}
\fitmath{.86\linewidth}{\zeta|_{P^\times}=1,\qquad
           \zeta^2=1,\qquad \zeta|_{U_K^{2j}}=1 .}
\end{equation}
In particular the squares at every induction from \(P\) match for either construction. The individual ratios at changes of height \(h<D\) with \(4(D-h)>2j\) are a single constant sign, and for \(h>D,\ 4(h-D)>2j\) they are one. These are statements about the changes of the marked construction, not uniqueness from a scalar converse over \(B\).
\end{lemma}
\begin{proof}
\proofstep{1}{Recovery of the monic}\hypertarget{proofstep:6533755}{}  By Proposition~\ref{calcs:F2.2} all roots for \(Z_1,Z_2\) against inductions from \(B/P\) coincide, also after Lemma~\ref{calc:255ve}. Here \(j=\Sw(\kappa_1\kappa_2)\) is the actual product
break, bounded above by \((u-2L-1)/2\) in \eqref{calc:306l}.
We use dual tests of depth \(s<D\) with \(2s\) odd and \(s>2j\) in the scaled letters. We may use every ordinary coefficient \(C\in B\) of that height, with every label there. In fact the compact quadratic field has break \(j\), the least inducing break is \(\le j\) by \eqref{calc:140b}, and at \(2s>4j\) the field is the compact one by \eqref{calc:259d}, exactly as in Lemma~\ref{calc:255q}. The shift by \(\chi_1\) is absorbed into the arbitrary line over \(B\).

We apply the odd lower scalar and quadratic formulas of \eqref{eq:calculation-178}. Varying the test label by all changes of height \(<s\) gives
\(M_1(C)/M_2(C)\in U_B^{>s}\)
for the two monics. Take \(s\) the closest smaller half-integer of odd numerator to \(D\), and four leading residues. The integral normalized Vandermonde recovers every coefficient difference through relative \(P\)-weight \(D/2\) with bounded rounding loss. Descend along the arbitrarily large scalings of Lemma~\ref{calcs:F1.30}; the odd eighth cutoff gives the strict precision. Align the types by Proposition~\ref{calc:255un}. Their identical determinants give the first assertion of \eqref{eq:calculation-221}. The same alignment over the enlarged fields gives the norm lift on the quotient of the labels: the transport corrections have the degree power on embedded elements and the principal quotient is invariant, as in Proposition~\ref{calcs:F1.20}.

\proofstep{2}{The weighted norm group}\hypertarget{proofstep:6535334}{}
We give a direct proof of the norm assertion after the two
monics have been aligned. In this step only \(D>2j\) is needed.
Put \(N=4D=-v_KG\), an odd integer. The common ordinary law
makes \(\zeta\) trivial on the grades above \(2D\). Testing on
\(B\) by the trivial line after removal of the common shift gives
\(\zeta(s_PG)^2=1\), with the raw scale \(s_P\) of
Lemma~\ref{calc:255uj}. Indeed the two induced lines are
\(1,\kappa_{B/P}\), and the second changes the argument by
relative grade at least \(4(D-j)>2D\).

Choose a uniformizer \(\pi_B\) and write
\(p=\Tr_{B/P}\pi_B,\ n=N_{B/P}\pi_B\). On
\(A=B\otimes_P K=K\oplus\pi_B K\) use the filtration
\[
 w(x+\pi_B y)=\min\{v_K x,2+v_K y\},\qquad
 \Xi=\zeta\circ N_{A/K}.
\]
Products respect this filtration since
\(\pi_B^2=p\pi_B-n\), \(v_K p\ge4\) and \(v_K n=4\).
It is the termwise filtration in the basis \(1,G^{-1},G^{-2},G^{-3}\)
over \(B\), by the distinct valuations modulo four in each
\(K\)-component. We will show that \(\Xi\) kills every
\(1+x\) with \(w(x)>0\).

Write \(V=G^{-1}\) or \(G\). For every \(a\in P\) with
\(w(aV)>0\) we have \(\Xi(1+aV)=1\). Indeed induce the
restriction of a line of \(P\) to \(B\), obtaining that line and
its twist by \(\kappa_{B/P}\). In \eqref{eq:calculation-178}
use coefficient \(-a\) for \(V=G^{-1}\), dividing out the
marked square. In \eqref{eq:calculation-179} use coefficient
\(-1/a\) for \(V=G\). The two line arguments agree through
grade \(2D\): the extra coefficient of order at least \(-j\)
changes them by relative grade at least \(4(D-j)\) below
\(D\), and at least \(4(2h-D-j)\) at height \(h>D\).
For integral \(a\) in the first case the claim already follows
from the ordinary cutoff. These tests give exactly
\(\zeta(1+aV)^2=1\).

Let \(h_-<D<h_+\) be the two adjacent half-integers of odd
numerator. We may suppose \(h_->2j\), automatic here since
\(D>5j/2\) and \(j\ge1\). For the use with just \(D>2j\)
one may first dilate as in Lemma~\ref{calcs:F1.30}.
The two grades \(4(D-h_-),4(h_+-D)\) are 1 and 3 in some
order. Denote them by \(r_V\) for \(V=G^{-1},G\), respectively.
For every \(a\in B\) with \(w(aV)=r_V\) we again have
\(\Xi(1+aV)=1\). Use the quadratic tests of Step~1 at
\(C=-a\) and \(C=-1/a\), respectively. Their inducing field is
\(B\) in both cases since \(2h_\pm>4j\). The lower formula
uses the marked square and the upper one has a common
reference factor. All other terms agree at the aligned monic.

Each positive grade has two residue lines. We exhibit leading
digits of elements in the kernel on both. For the first line
\(K\), an odd grade uses \(aV\) with \(a\in P\), choosing
the sign of the power of \(G\) modulo four. Grades divisible
by four come from \(P\). At grade \(t\equiv2\pmod4\) use
\[
 \frac{(1+aV)(1+b'V)}{1+(a+b')V}
    =1+\frac{ab'V^2}{1+(a+b')V}
\]
with \(v_K V\equiv1\pmod4\) and \(a,b'\in P\) giving
grades \(1,t-1\). Thus \(\Xi\) kills all principal units of
\(K\) by successive cancellation.

On the second line \(\pi_B K\), grade \(2\bmod4\) comes
from \(B\), whose norm is in \(P\). At an odd grade \(t\)
choose \(r_V\equiv t\pmod4\) and \(a\in\pi_B P\) with
\(w(aV)=t\). At \(t=r_V\) use the quadratic test itself.
For \(t>r_V\) take the ratio of the tests with coefficients
\(a_0+a,a_0\) in \(1+aV\), where \(w(a_0V)=r_V\).
Its leading increment is \(aV\). Finally at \(t\equiv0\pmod4\)
use the displayed product with \(r_V=1\),
\(a\in\pi_B P\) of increment grade one and \(b'\in P\)
of increment grade \(t-1\). Both \(a\) and \(a+b'\) give
the same allowed quadratic height. The leading term
\(ab'V^2\) is on the second line. In every construction
a free residue unit gives all nonzero digits. This proves
the norm assertion by successive cancellation and continuity.
If a dilation was used, the two norm maps commute with
scalar extension and the lifted quotient on embedded
principal units is the odd degree power. This descends
the assertion since principal characters have two-power order.

In particular \(\zeta^2=1\) on principal units of \(K\).
The ground units and \(s_PG\) complete the proof on
\(K^\times\), since the residue fields coincide and
\(N\) is odd. Taking \(1+\pi_B x\) gives
\begin{equation}\label{eq:calculation-223}
\fitmath{.86\linewidth}{\zeta(1+p x+n x^2)=1\qquad(v_K x\ge-1).}
\end{equation}
Indeed \(w(\pi_B x)=2+v_Kx>0\) in this range. Here \(v_K n=4,\ v_K p=2(j+1)\), since \(j< v_P2\) and the trace term gives the different.

\proofstep{3}{The odd digits}\hypertarget{proofstep:6537421}{}  Every element of \(P^\times\) is a square in \(K\) through relative grade \(4b\). To see this, the two odd-power coefficients of the monic in \eqref{eq:calculation-167} have strict relative weight \(>b\) in \(P\)-orders. In the main expression the cubic contains 2, and the linear term has the gain \(b\) plus the positive trace gap \(R+v_P p_0\). The adjoints gain \(L/2>b\). Take a uniformizer \(z\) equal to a ground power of \(\pi_P\) times \(G\) or \(1/G\); the two odd-power terms of its monic have the same strict relative estimate. Its constant \(a_0\) is a uniformizer of \(P\). For an explicit check, solve for \(a_0\) in the equation for \(z\), expanding the quadratic coefficient in powers of \(a_0\) with residue lifts. Substitution starting at \(-z^4\) gains at least two grades per step since that coefficient is a nonunit multiplied by \(z^2\). Through grade \(4+4b\) the result has only even powers in \(z\), since the omitted odd terms have higher grade and \(v_K2>4b\). Expanding any unit in \(a_0\) now gives the assertion by taking square roots of residue lifts. This deals also with inverses.

If the last nontrivial principal grade \(t\) of \(\zeta\) exceeds \(4j\), take \(v_Kx=t-2j-2\) in \eqref{eq:calculation-223}; the linear term alone leads, a contradiction. At grades \(t\le4j\) an even last grade is impossible by squares since \(v_K2\ge4i>4j\). For an odd \(2j<t<4j\) take again \(v_Kx=t-2j-2\ge-1\). The endpoint \(t=2j+1\) uses \(v_Kx=-1\) and has
norm term of grade two. In general the norm term has grade
\(2t-4j>0\). Replace \(n\) by a square using the preceding paragraph; the error has grade \(>2t-4j+4b>t\). Thus \(1+n x^2\) is a square through grade \(t\), the cross term with 2 being invisible. Divide \eqref{eq:calculation-223} by it. Varying the leading coefficient of \(x\) now gives every grade-\(t\) value from the linear term, a contradiction. This proves \eqref{eq:calculation-221}. The last claims follow from the low and high scalar quotients at the aligned odd coefficient.

\proofstep{4}{Limits of scalar detection on \(B\)}\hypertarget{proofstep:6539393}{}  The scalar identities on \(B\) alone cannot discard a quadratic field-label quotient trivial on \(P^\times U_K^{2j}\). Indeed at a scalar change over \(B\) the induced test over \(P\) is scalar or has a scalar shift of a minimal core. If the minimal depth exceeds \(2j\), its compact field is \(B\) by \eqref{calc:259d}. For its coefficient \(C\) including the shift, at depth \(h\ne D\) the norm argument is a square through grade \(2j\): the constant and quadratic terms are squares there by the preceding approximation, and the trace term has relative grade at least \(2j+4|D-h|>2j\), by the quadratic trace ideal. Normalize by the dominant term before applying this assertion. If the core depth is \(\le2j\), remove it first in the argument; the error has grade at least \(4(D-2j)>2j\), and the scalar shift alone gives a square. This also works for two lines differing by the quadratic character. Ground factors and the squared marked value cause no further constraint. Thus all the compositum scalar comparisons are insensitive to such a change. This explains precisely why a further individual argument is needed; there is no claim that every such quotient occurs between the two canonical maps.

One can count the remaining characters exactly. Put
\(q=|k_P|=|k_K|\). By Step~3 and \(2j<4b\), we have
\(P^\times\subset K^{\times 2}U_K^{2j}\). Thus the characters
satisfying \eqref{eq:calculation-221} are the dual of
\(K^\times/(K^{\times 2}U_K^{2j})\). On \(U_K^1/U_K^{2j}\)
squaring has kernel \(U_K^j/U_K^{2j}\), of order \(q^j\),
since \(v_K(2)>2j\). Residue units are squares and valuation
contributes a factor of two. There are therefore \(2q^j\)
such characters. Prescribing their value at \(s_PG\) leaves
\(q^j\), since its valuation is odd.
\end{proof}

\subsection{Change of inducing field and recovery of the ordinary coefficient}

\begin{lemma}[Transition of the compact relative class]\label{calcs:F2.4}\label{calc:255vh}
Assume \(2L<u<m\) and \(m>4e_F\). For one arithmetic parameter, compare its compact inverses at two distinct minimizing pairs using the same least-break mark on both. Their relative quadratic classes admit a common ordinary coefficient. Their full label quotient is quadratic, trivial on \(F^\times\), and has the norm-kernel decomposition and principal norm compatibility displayed below. Consequently all minimizing squares agree; the individual signs at other minimizing pairs are not determined by this conclusion.
\end{lemma}
\begin{proof}
Assume \(2L<u<m,\ m>4e_F\) and fix a least-break induced mark \(T\). For one fixed arithmetic \(Y\) let \(\Pi_1,\Pi_2\) be its two compact inverses at two distinct pairs of minimizing fields. We use the mark \(T\) from the first pair on \emph{both} compact inputs. This is allowed by the common minimizing locus. We use \(j\) for the positive break of the product of the two quadratic characters as in Lemma~\ref{calc:255vg}. Then the two relative classes in \eqref{calc:269b} have one and the same ordinary coefficient \(g\). On \(J=E[g]\) their full label quotient \(\xi=\Lambda_2/\Lambda_1\) satisfies
\begin{equation}\label{eq:calculation-224}
\fitmath{.86\linewidth}{{\xi|_{F^\times}=1,\quad \xi^2=1,\qquad
  \xi=\xi_0\,\kappa_{J'/J}^{\,\epsilon},\qquad
  \xi_0|_{U_J^{2j}}=1,\quad \epsilon\in\{0,1\}.}}
\end{equation}
Here \(H_E=\ell(H)\), with the affine map
\(\ell:P\longrightarrow E\) of Lemma~\ref{calc:255uj}, and
\[
 J'=J[W],\qquad W^2+H_E W-H_Eg=0 .
\]
In \(J\) the element \(g/H_E\) has odd valuation
\(-B_0=-4b\). Since \(B_0<L=m-2i\) and \(L<2i\)
in this range, \(B_0<2v_J(2)\). Thus \(J'/J\) is quadratic
of break \(B_0\). Indeed \(W/H_E\) solves \(x^2+x=g/H_E\).
Multiplying \(x\) by a uniformizer of \(J\) to the power
\((B_0+1)/2\) gives an Eisenstein equation with derivative
of \(J'\)-order \(B_0+1\). In particular the height on \(J\) is at most \(B_0=4b\), and that on \(E\) is at most \(\lfloor 2b\rfloor\). The assertion about the full quotient includes the value on a uniformizer.

Indeed, apply the \emph{first} map to both compact classes, giving \(Y,\widetilde Y\). The two outputs at \(\Pi_2\) are \(\widetilde Y,Y\), so Lemma~\ref{calcs:F2.3} applies in this order with the roles of numerator and denominator chosen to give \(\widetilde Y/Y\) in root quotients. Write \(\zeta\) for the resulting label quotient over \(P\). The two compact classes have the same centre by Proposition~\ref{calc:255ur}, hence \(\xi|_{F^\times}=1\) once the coefficient is aligned.

In the lifts of Lemma~\ref{calc:255ve} the effect of a further change of height \(\le R/2\) at any low test \(z\) cancels in the odd root quotient: the ratio of the two arguments \(G-z\) is a principal unit of grade at least
\(4(D-R/2)=2L>2j .\)
The quotient is the norm lift under scaling, and the height bound scales with the ramification degree. The marks used for \(\Pi_2\) can be taken at \(T\) throughout the first map. Thus the variation giving \eqref{eq:calculation-194} works verbatim without requiring equality of the absolute roots. It gives the common \(g\) by the norm and trace probes there. In particular \(\xi\) is trivial at orders \(>R/2\) in \(E\)-units.

Use the filtered \(F\)-linear identification
\[
 \iota:J'\longrightarrow K,\qquad
 \sum_{a=0}^3 x_a W^{-a}\longmapsto
 \sum_{a=0}^3\ell^{-1}(x_a)G^{-a},\qquad x_a\in E .
\]
Only the reciprocal bases are identified exactly. We claim
\begin{equation}\label{eq:calculation-225}
\fitmath{.86\linewidth}{\xi(N_{J'/J}v)=\zeta(\iota v)
                           \qquad (v\in U_{J'}^1).}
\end{equation}
For a single linear factor of positive increment weight use
\eqref{eq:calculation-178} and \eqref{eq:calculation-180} on
one inducing change \(z\), with the corresponding compact change
of ordinary coefficient \(X=\ell(z+z^2/H)\) on grades \(>R/2\).
In the ratio between the two inputs the common monics remove
the testing labels and the trace terms. Moreover
\[
 N_{J'/J}(1-\ell(z)/W)
   =1-\frac{\ell(z)+\ell(z)^2/H_E}{g}.
\]
Replacing the numerator by \(X\) changes the unit by relative
order \(>R/2\) in \(E\)-orders. Indeed the affine product error
has gain \(L>R/2\), and both numerator terms divided by \(g\)
have positive order. This proves the identity for these factors.

We justify multiplication of the factors, since \(\iota\) is
only a linear identification. Measure orders over \(E\) and
\(P\), so \(W,G\) have order \(-D\). Both reciprocal bases have
four distinct weights modulo one. The monic of \(W\) is
\[
 H_E^2\bigl(n-p\,\phi_E(Z)+\phi_E(Z)^2\bigr),\qquad
 \phi_E(Z)=Z+Z^2/H_E ,
\]
with \(p=\Tr g,\ n=Ng\). The corresponding monic of \(G\)
can be taken to be \eqref{eq:calculation-167} by the ordinary
alignment. We spell out the precision. For \(0\le a\le3\) the adjoint
bound in Lemma~\ref{calc:255uk} gives
\[
 v_P(H^2d_a)\ \ge\ -2L-2R+aD+L/2
                    \ =\ -(4-a)D+L/2 .
\]
This uses the adjoints at the fixed coefficient. The weaker
bound for a varying family is unnecessary. In the other terms
each affine product gains \(L\) by Lemma~\ref{calc:255uj},
also for inverses by multiplying back. Each monomial in the
coefficient of \(Z^a\) has order at least \(-(4-a)D\), and
the constant has exact order \(-4D\). Thus for the monic
reciprocal polynomials, obtained by reversal and division by
the constant term, their coefficients \(c_a,c'_a\) of degree
\(a\) over \(E,P\) satisfy
\[
 v_E(c_a),\,v_P(c'_a)\ge(4-a)D,\qquad
 v_P(c'_a-\ell^{-1}c_a)\ge(4-a)D+L/2 .
\]
For example, reducing \(W^{-4}\) replaces weight \(4D\)
by terms of weight at least \(4D\), and their errors gain
at least \(L/2\). Repeated reduction therefore gives
\[
 v_K\bigl(\iota(xy)-\iota(x)\iota(y)\bigr)
 \ \ge\ v_{J'}x+v_{J'}y+2L
\]
in integral grades. The distinct basis weights prevent a loss
in passing from monomials to \(x,y\). Hence products of
principal units, and their inverses by multiplication back,
are respected modulo grade \(2L+1\). On \(K\) such an error is killed by \(\zeta\),
since \(2L>2j\). On \(J'\) it has integral grade at least
\(2L+1\). Its norm correction has \(J\)-grade at least
\[
 \min\{2L+1,\lfloor(2L+1+B_0+1)/2\rfloor\}>R
\]
by the trace ideal and the norm of the increment, and hence
is killed by \(\xi\).

Apply the four-pair generation of Proposition~\ref{calc:255un}
to the embedded unit \(\iota v\) after sufficiently large odd
scaling as in Lemma~\ref{calc:255ve}. The affine identification
and the displayed polynomials extend in the original bases.
All the bounds scale, and one may approximate to any further
fixed precision. Transfer the product back by the preceding
estimate. The principal labels are norm lifts, so on the two
embedded arguments we get \eqref{eq:calculation-225} to the same
odd power. Principal values have two-power order, proving the
identity on the ground.

If \(v\in U_{J'}^{2j}\), its image has the same lower bound on the order of the increment. Since \(2j<B_0\), the norms of this group are exactly \(U_J^{2j}\cap N(J'^\times)\). Indeed a norm in that group comes from a unit with residue one, and an increment of grade \(0<l<2j\) would have norm
increment of exactly grade \(l\). Indeed the norm term has
grade \(l\) and the trace term has grade at least
\(\lceil(l+B_0)/2\rceil>l\). By \eqref{eq:calculation-225} and quadratic norm reciprocity this proves the last part of \eqref{eq:calculation-224}. In particular \(\xi\) kills \(U_J^{B_0+1}\).

To check the square, let \(v\in U_J^1\), so that the left side of \eqref{eq:calculation-225} is \(\xi(v)^2\). The image of \(v\) in \(K\) is a square through grade \(2j\). In fact expand \(v-1\) in \(1,g\) over \(E\); the terms separately have positive weight. Substitute \(g=W+W^2/H_E\), where the first summand has relative grade \(B_0\). Applying the product bound to \(W\) and \(W^{-1}\) gives
\(\iota(W)/G\in U_K^{2L}\). Since \(2j<B_0< L\),
the transferred increment through grade \(2j\) is therefore
a sum of even powers of \(G\) with coefficients in \(P\). Those coefficients are squares through grade \(4b\) by Lemma~\ref{calcs:F2.3}, and the cross terms with 2 are invisible. Thus \(\zeta(\iota v)=1\). Residue units are already fixed by the ground restriction. At the mark itself \eqref{eq:calculation-175} and the odd standard give
\(\xi(\gamma g)=\zeta(sG).\)
Its square is one by Lemma~\ref{calcs:F2.3}. The valuation of \(\gamma g\) is odd and a ground uniformizer has valuation four. This proves the full square assertion and \eqref{eq:calculation-224}.

\proofstep{1}{Individual minimizing squares}\hypertarget{proofstep:6546266}{}  Fix \(\Pi_1\) and its first answer \(Y\). At every minimizing test \(T_\alpha\), the quotient of the arithmetic root by the root of \(\Pi_1\) is exactly
\begin{equation}\label{eq:calculation-226}
\fitmath{.86\linewidth}{\xi(\gamma(g-X))^{-1},}
\end{equation}
using the second inverse at the test representation's pair and the ordinary midpoint \(X\) of \(\alpha\) for the first mark. Take \(\xi=1\) for the original pair. Indeed \eqref{calc:306l} exhausts these tests, the second map matches individually there, and \eqref{calc:267a} gives \eqref{eq:calculation-226} since the scalar change has height \(<R\). Hence all individual minimizing squares agree, with no restriction on the weak break. The same holds for every induction from any of the fields of \eqref{calc:306l}, minimizing or not, by Lemma~\ref{calcs:F2.3} applied instead to the two outputs of \(\Pi_1\) on the test field. In particular the individual signs themselves agree there for every unequal full depth: on that field the shifted height is at least \(m-i\), so the strict upper bound \(4(h-D)>2j\) of Lemma~\ref{calcs:F2.3} applies. For a lower-depth induction this follows from restriction of its two constituents, and for a higher-depth induction from the quadratic upper numbering rule. These conclusions leave the individual signs \eqref{eq:calculation-226} at other minimizing pairs undetermined.
\end{proof}

\begin{proposition}[Recovery of the ordinary quartic from mixed tests]\label{calcs:F2.5}\label{calc:255vi}
We use the mixed comparison of Proposition~\ref{calc:255vf} in \(m\le u<2m\), number the fields so that \(i_1\ge i_2\), and set \(P=P_1\), \(L=m-2i_1\), \(D=(u/2+L)/2\), \(b=D-L\). If the break \(j\) of \(P_1P_2/P\) satisfies
\begin{equation}\label{eq:calculation-227}
\fitmath{.86\linewidth}{j<2b,}
\end{equation}
then the two arithmetic outputs at the same compact input, restricted to \(P\) and divided by \(\chi_1\), have the same ordinary quartic polynomial through relative precision \(D/2\). This assertion does not identify their remaining field labels.
\end{proposition}
\begin{proof}
The mixed comparison has a further consequence for \(m\le u<2m\). Here is a separation calculation which does not assume that the ramified testing field is the compact field. In particular the trace correction coming from the quadratic character must be kept in the argument.

Write \(i=i_1\), \(R=u/2\), \(j=j_1\), and \(B=P_1P_2\). The argument includes the case in which the mixed quadratic coefficient moves away from \(B\). We use Proposition~\ref{calcs:F2.2}, semilinear invariance and rank two.

In fact \(j=i_2+i_3-i_1\le i_2\le i\le L\) since
\(i_3\le i_1\), and \(j\le j_2\).
Also \(j<v_P2=2e_F\). Equality would force all three
quadratic breaks to be \(2e_F\). On that grade there is
only one possible nontrivial quadratic restriction. Indeed
the squares from grade \(e_F\) have residue image
\(x\mapsto x^2+\overline{(2/\varpi^{e_F})}\,x\)
of binary codimension one, so the product of two such
characters is trivial there.
Now \eqref{eq:calculation-227} is automatic if \(j<L\). For the latter apply the automorphism over \(P_2\) to the quotient of the two lifted lines in Proposition~\ref{calcs:F2.2}. The conjugate ratio has height \(2L-j\) by restriction since \(L>j\). The automorphism gains \(j_2\) on increments; thus the original height is at least \(2L-j+j_2\). Comparing to \(2D-j\) gives \(j\le j_2<2b\) by the strict half-integral gap. The same argument works for \(j=L\) if the conjugate ratio retains its height on restriction. We do not assume this at a collision of the leading characters. In particular in the calculation below
\(D>3j/2,\qquad D<2L,\qquad i>b .\)
Let \(M_1,M_2\) be the two odd monics and \(G_1,G_2\) their roots as in Lemma~\ref{calc:255us}. We use \(P\)-orders throughout, assigning the variable \(W\) order \(-D\). A coefficient of \(W^a\) in a monic difference has relative weight \(v_P(\Delta A_a)+(4-a)D\). Distinct indices \(0\le a\le3\) have distinct fractional parts. Work also after Lemma~\ref{calc:255ve}, with letters scaled. All original strict gaps then tend to infinity. The quadratic testing inputs below are for the odd parameters, so the common line removed from the arithmetic answers is included in the test on \(B\).

\proofstep{1}{Initial coefficient precision from mixed probes}\hypertarget{proofstep:6550556}{}  Take \(s<D\) with \(2s\) odd, \(D-s\) positive and bounded in the scaled units. A line on \(B\) of height \(2s-j\) gives an odd quadratic of Swan \(2s\) on \(P\). Its conjugate ratio has height \(L_s=2s-2j>0\) by the odd uniformizer calculation of \eqref{calc:241c}. Fix an integer \(0\le d<\min(s,L_s)\).
Changes through height \(d\) give all compact label changes
through \(d\) at the same ordinary coefficient \(C_*\).
Indeed the two Mackey differences have heights at most
\(d\) and exactly \(L_s\), so the common-group calculation
of Proposition~\ref{calc:255ut} puts the quotient label in
this range. Conjugation cannot identify two choices, since
it would cost \(L_s\). Fix the value of the quotient on a
uniformizer of \(P\), which is preserved by the determinant.
Both counts are \(2(q_P-1)q_P^d\), where \(q_P\) is the
residue size. Both quadratic fields are totally ramified,
even if the coefficient field differs from \(B\).
The ratio of the test arguments for the two quartics is
\(\mathcal{R}(C_*)=M_1(C_*)/M_2(C_*).\)
The two principal arguments in the quartic labels stay
fixed in this variation. Thus \eqref{eq:calculation-178}
puts \(\mathcal R(C_*)\) in \(U^{d+1}\) of the coefficient
field, since it is already a unit. Taking \(d\) maximal gives
\(P\)-order at least \(\min(s,L_s)/2\) for its increment. Evaluation of the difference loses at most \(3(D-s)\) on its leading weight, since the original distinct weights have increasing gaps. Descending gives relative precision at least \(\min(D/2,D-j)\). This proves the assertion if \(j<D/2\), by the fractional parts. Equality \(j=D/2\) is impossible. In what follows \(j>D/2\).

\proofstep{2}{Odd coefficients and odd power sums}\hypertarget{proofstep:6551647}{}  Set \(q_*=j-D/2\). The individual odd coefficients of either monic have weights strictly above \(q_*\). Indeed in the difference \(M'-M\) of Lemma~\ref{calcs:F1.19}, an odd coefficient of least weight \(c\le q_*\) contributes at weight \(c+b\le D/2\) by translation by \(H\). The even terms of weight at least zero gain \(\min(2b,i)>c+b\), since \(b>j/2,\ i-b>q_*\). Conjugation and the multiplier error gain \(i\). This contradicts ordinary invariance.

Moreover the odd coefficients of the difference have weights \(>D/2\). Here polynomial invariance alone would be insufficient. To check the last-column argument of Lemma~\ref{calcs:F1.19} in this situation suppose the least odd difference weight is \(c<D/2\), and put \(k_0=D-j\), a lower bound for every difference weight. Then
\begin{equation*}
\fitmath{.987\linewidth}{c-k_0<q_*<\min(b,i-b),\qquad
       l=L-c>c-k_0,\qquad D/2+k_0>b+c .}
\end{equation*}
In the difference of \(M'-M\) the even changes gain at least \(\min(2b,i)\) beyond \(k_0\), so the leading term is still \eqref{eq:calculation-191}. In \eqref{eq:calculation-192} at \(f=1+xW^r,\ v_Px=rD+l\), variation against the unchanged companion error is killed by the last inequality. In the second trace, extra translations, multiplier errors and denominator increments gain respectively \(b,i-b,l\) beyond the basic estimate with \(k_0\) in place of \(c\). All exceed \(c-k_0\). The determinant quotient is ordinary since \(l+k_0>L/2\); its higher increments are killed by \(l>c-k_0\). Thus its linear term cancels the second trace just as there, including any earlier digits (the multiplier \(r\) is odd and \(v_P2\ge i\)). The first trace still has exactly the nonzero last-column residue \(r x H\Delta A_a\) times a unit. Varying \(x\) is a contradiction.

Take identical odd coefficients by the ordinary alignment. If there is a remaining difference, let its least weight be \(k\), at the unique index \(a=0\) or \(2\), so
\begin{equation*}
\fitmath{.86\linewidth}{D-j\le k<D/2,\qquad T=D-k,\qquad
                    x=T-j/2>0 .}
\end{equation*}
Here \(D/2<T\le j<2D/3\), so
\[
 \begin{gathered}
 0<x<D/2,\qquad 2x>D/2-q_*,\\
 x+D-j>T,\qquad k+2x=D+T-j>D-j/2 .
 \end{gathered}
\]
In particular the square approximation through weight \(D/2\)
for an increment starting at \(2x-O(1)\) requires less than
\(q_*\) in relative precision after dilation. For \(q'>q_*\)
one has \(k+q'+2x>D\) and \(k+q'>D/2\).
We use \(q>q_*\) no larger than the two individual odd weights or \(v_P2\), with increasing gap after scaling. For any integral exponent \(n\), positive or negative, the two traces of \(G^n\) differ with gain at least \(k+q\) from weight \(-nD\). Indeed in the expansion of \(M'/M\) with prime here denoting formal derivative, the numerator has gain \(q\), its change gain \(k+q\), and the denominator changes with gain \(k\). Expand at zero or infinity, using the leading constant or monic term. The zeroth power is constant. In particular for any common convergent rational expression \(U(W)\) of the kind below, with \(U-1\) of formal weight at least \(2x-O(1)\) and both evaluations of increment order \(>D/2\), we have
\begin{equation}\label{eq:calculation-229}
\fitmath{.86\linewidth}{\mathcal{L}(U):=\lambda_1(U(G_1))/\lambda_2(U(G_2))=1 .}
\end{equation}
In fact the ordinary traces agree since \(k+q+2x>D\), by \(q>j-T\). Formal weights here use expansions in \(1/W\) with principal denominators. The bounded losses in this proof are independent of the scale.

\proofstep{3}{Removing squares before the quadratic probe}\hypertarget{proofstep:6554849}{}  Write \(c_0\) for an ordinary coefficient of \(\kappa_{B/P}\) at the normalized additive character on \(P\), of height \(j\). A ground line \(\alpha\) of height \(<D\) with midpoint \(z\) on grades \(>D/2\) gives the two lines \(\alpha,\alpha\kappa_{B/P}\) in the mixed comparison. Their principal product argument is
\(H_z(W)=(1-z/W)(1-(z+c_0)/W).\)
For \(z,z'\) of height \(<D\) with \(v_P(z'-z)\ge-D+x-O(1)\), choose the corresponding lines differing by one of height \(\le D-x+O(1)\), possible since \(x<D/2\). Then
\begin{equation}\label{eq:calculation-230}
\fitmath{.86\linewidth}{\mathcal{L}(H_{z'}/H_z)=1 .}
\end{equation}
Here are the test-label details. In the split quotient the other variable factors are \(\alpha(\mathcal{R}(z)\mathcal{R}(z+c_0))\) and \(\kappa_{B/P}(\mathcal{R}(z+c_0))\). The ratio \(\mathcal{R}-1\) has weight at least \(k\), with its odd powers gaining a further \(q\), by geometric inversion. Hence the first product argument is 1 through weight below
\(k+\min(k,2(D-j),q+D-j,v_P2).\)
Each entry in the minimum exceeds \(j/2\): use \(D>3j/2\) and \(k\ge D-j\). This kills the change of line since \(D-x=k+j/2\). Varying \(z\) gains another \(x-O(1)\) in this product estimate, enough for the unchanged line. In the second factor the change gains at least \(\min(2x,x+q,x+v_P2)-O(1)\) beyond \(k\). Here \(k+2x=D+T-j>j\) and \(k+x+q=D-j/2+q>j\). These estimates follow by expanding each even power as a power of \(z^2\) and retaining the term with 2. This proves \eqref{eq:calculation-230} by \eqref{eq:calculation-178}; all marked constants cancel.

The ratio \(H_{z'}/H_z\) differs from \(((1-z'/W)/(1-z/W))^2\) at weight at least \(x+D-j-O(1)>T\), since \(D>3j/2\). Its increment has weight at least \(2x-O(1)\). Thus \eqref{eq:calculation-229}, \eqref{eq:calculation-230} give the same identity for the square. Now suppose \(U-1\) has formal weight at least
\(2x-O(1)\) and \(U(G_1)\) is a square modulo increments
of order greater than \(D/2\). If the square root can be
chosen principal with increment of order at least
\(x-O(1)\), then \(\mathcal{L}(U)=1\).

Indeed generate that root in \(K_1\) by four pairs of linear factors as in Proposition~\ref{calc:255un}, at heights \(\lfloor D\rfloor\) with differences of relative order at least \(x-O(1)\); the inverse Vandermonde and division by the normalized variable cost only bounded order. The product square has formal increment weight \(\ge2x-O(1)\). After dividing it out the two evaluations of the remaining common expression are both ordinary: transferring its coefficients in reciprocal power bases changes the evaluation by order \(\ge k+2x-O(1)>D/2\) by monic division. We now use \eqref{eq:calculation-229}. This step does not identify the two nonordinary field characters on different fields.

\proofstep{4}{A mixed probe that detects the even coefficient}\hypertarget{proofstep:6557827}{}  We use the same \(s\) as above, and a line \(\theta\) on \(B\) with raw coefficient \(C\) of \(B\)-order \(-2s\), for the trace of the normalized character on \(P\). For its induced compact coefficient \(C_*\) take
\(p=\Tr_{B/P}C+c_0,\qquad n=N_{B/P}C\)
as trace and norm. For the trace use the determinant on grades \(>s/2\).
For the norm, a line over \(P\) of height \(l<s/2\) pulls
back to height at most \(\max(l,2l-j)<(2s-j)/2\).
Indeed \(s>j\). The quotient of the twisted standard by
the standard is the inverse value of the twisting line at
the compact norm, by the ordinary shell calculation in the
proof of Lemma~\ref{calcs:D1.2} with zero shift. Induction
cancels its constant in this quotient, and the Tate shell
over \(B\) gives the inverse value at \(N_{B/P}C\).
The ratio of the norms thus belongs to \(U_P^{\lceil s/2\rceil}\),
since \(s/2\) is nonintegral.
Companion alignment therefore permits the displayed exact
representatives. The trace ideal gives \(v_P p+D\ge j/2\),
using \(D-j>j/2\).

For later use, change \(C\) to \(C+d_C\), and write
\(w=D+v_B(d_C)/2\). For the new trace and norm one has
\[
 \begin{aligned}
 v_P(\widetilde p-p)+D &\ge w+j/2,\\
 v_P(\widetilde n-n)+2D
      &\ge\min(2w,w+D-s+j/2).
 \end{aligned}
\]
Indeed the norm change is \(N d_C+\Tr(C^\sigma d_C)\),
where \(\sigma\) is conjugation over \(P\), and
\(\Tr(\pp_B^l)=\pp_P^{\lfloor(l+j+1)/2\rfloor}\).
In particular the second bound is \(2w\) for \(w\le j/2\).

Set \(k_s=k+a(D-s)\). Since \(a=0,2\) and
\(k=v_P(\Delta A_a)+(4-a)D\), the height \(2k_s\) is
integral. It is less than \(2s-j\) after dilation since
\(2k<D\), \(j<D\) and \(D-s\) stays bounded. Change \(\theta\) by a line \(\beta\) of height \(2k_s\) with arbitrary leading character. Its ordinary raw coefficient of \(B\)-order \(-2k_s-j\) can be added to \(C\), since \(2k_s<2s-j\). Now \(w=x-a(D-s)\le j/2\) since \(T\le j\).
The respective gains are at least \(T-O(1),2x-O(1)\). In particular
\begin{equation*}
\fitmath{.987\linewidth}{U(W)=\frac{1-\widetilde p/W+\widetilde n/W^2}
                    {1-p/W+n/W^2}}
\end{equation*}
satisfies the square criterion of Step~3, so \(\mathcal{L}(U)=1\). Indeed the trace change is above \(D/2\); in the denominator the trace costs at least \(2x+j/2-O(1)>D/2\) after multiplication. It remains to take a square root of the increment \((\widetilde n-n)/(G_1^2+n)\). Every ground element is a square in \(K_1\) through any relative precision strictly below \(q\), by the even uniformizer expansion of Lemma~\ref{calc:255vg} using the individual odd-weight estimate above. Only \(D/2-2x+O(1)<q\) is needed, and \(G_1^2\) dominates \(n\). The cross terms with 2 are invisible since \(v_P2\ge i>D/2\) in this case. Thus the first label quotient is one.

Finally write \(\mathcal{R}(C_*)=a_*+b_* C_*\).
In the basis \(1,W\) of weights \(0,-D\), reduce modulo
\(W^2-pW+n\). This preserves lower weight bounds, and
\(M_2/A_0\), with \(A_0=M_2(0)\), is one plus a positive
weight increment, since \(v_P n+2D=2(D-s)>0\).
In \((M_1-M_2)/A_0\) the term at index \(a\) therefore
gives the whole leading constant digit
\(\Delta A_a(-n)^{a/2}/A_0\). All other coefficient gaps
increase under dilation. In particular
\[
 v_P(a_*-1)=k_s,\qquad v_P b_*-D\ge k+q',
 \qquad q'=\min(q,j/2,D-j)>q_* .
\]
For the second estimate, an odd term in the reduction or
the geometric inverse costs an odd coefficient or a factor
of \(p\). The numerator difference has only even powers.
Moreover changing the quadratic relation gains at least
\(2x-O(1)\) in the reduction of every monomial, since
\(T\ge2x\). For the inverse apply this bound term by term in the
geometric expansion. Thus
\(v_P(\widetilde a_*-a_*)\ge k+2x-O(1)\).

There is no boundary term from the linear coordinate.
Its increment after division by \(a_*\) is ordinary since
\(k+q'>D/2\), and the following estimate makes the phase trivial on each probe.
\[
 v_P\!\left(\frac{b_*}{a_*}(p^2-2n)\right)
     \ge k+q'+j-D>0 .
\]
Indeed \(\tr(C_*^2)=p^2-2n\), \(v_P2\ge j\) and
\(k\ge D-j\). The same bound holds with tildes.
On the constant coordinate the determinant has height
at most \(\max(j,s-j/2)=s-j/2\), strictly below
\(k+2x-O(1)\) after dilation. It kills the change of
argument. Its own change is \(\beta|_{P^\times}\), so
the only remaining factor is \(\beta(a_*)\).
This is nontrivial for a suitable leading character because \(v_B(a_*-1)=2k_s\). It contradicts Proposition~\ref{calcs:F2.2} and \eqref{eq:calculation-178}. This eliminates the last even difference and proves the full ordinary assertion. No equality of the remaining labels has been used.
\end{proof}

\begin{lemma}[The cutoff for the odd label discrepancy]\label{calcs:F2.6}\label{calc:255vj}
Continue with \eqref{eq:calculation-227}. On the common power basis let \(\zeta\) be the quotient of the odd field labels. Then, in \(P\)-orders,
\begin{equation}\label{eq:calculation-232}
\fitmath{.86\linewidth}{{\zeta|_{P^\times}=1,\qquad
       \zeta|_{U_K^{>4b}}=1,\qquad \zeta^4=1 .}}
\end{equation}
In the subgroup notation the exponent \(4b\) is in integral \(K\)-grades. If \(j<i\) the endpoint \(4b\) is killed as well. If \(j<D/2\) one has \(\zeta^2=1\). In particular for any change on the first field of height \(h>D+b=R\) the individual standards agree, and for the low changes the quotient is unchanged by any further change of height \(<L\). These are statements for the two arithmetic outputs at a common compact input.
\end{lemma}
\begin{proof}
The ground restriction in \eqref{eq:calculation-232} follows from the determinant. The mixed scalar comparisons apply over all towers of Lemma~\ref{calc:255ve} with the norm lift of this quotient. First we need the following absolute precision for either invariant odd monic. Its odd coefficients have relative weight at least
\begin{equation}\label{eq:calculation-233}
\fitmath{.86\linewidth}{q_0=\min(b,i-b).}
\end{equation}
For if the minimum \(c\) of the odd weights were smaller, translation gives the unique first term of weight \(c+b\) in \(M'-M\), all even terms gaining at least \(\min(2b,i)\). Ordinary invariance implies \(c+b>D/2\). Apply \eqref{eq:calculation-192} to this single monic with \(l=L-c\) and \(r\) as there. Here \(l>c\), since \(c<i/2\). The second trace apart from its first \(r xH\tr(X^r)\) is killed by the further gains \(b,i-b,l>c\). The determinant is ordinary since \(l>L/2\); its linear term cancels the indicated trace, higher terms being killed by \(2l>L\). On the first side the last column of weight \(c+b\) gives the same nonzero residue as in Lemma~\ref{calcs:F1.19}, impossible. This proves \eqref{eq:calculation-233}. Thus ground elements of \(P\) are squares in \(K\) through every relative precision strictly below \(q_0\) in \(P\)-orders by the uniformizer calculation of Lemma~\ref{calc:255vg}.

Suppose that the last nontrivial principal grade in \(P\)-orders is \(t>b\), or \(t=b\) when \(j<i\). The two strict inequalities needed below are
\begin{equation}\label{eq:calculation-234}
\fitmath{.86\linewidth}{t>j/2,\qquad j-t<q_0 .}
\end{equation}
They follow from \(j<2b,\ j\le i\). The last grade scales exactly in the towers by norm and trace.

If \(j<D/2\), use step~(2) of Lemma~\ref{calcs:F2.3} through
\eqref{eq:calculation-223}. Its proof needs just \(D>2j\) and the aligned monic. In particular all squares of principal units are killed and the value at \(s_PG\) squares to one, proving the full square assertion. If \(t>j\), the linear term in \eqref{eq:calculation-223} at \(v_K x=4t-2j-2\) gives a contradiction. For \(t\le j\), an even integral last grade \(4t\) is impossible by squares. At an odd last grade use that same \(x\): the norm term has order \(2t-j>0\) in \(P\)-units. It is a square through \(t\) by \eqref{eq:calculation-233}, \eqref{eq:calculation-234}, since \(v_P2\ge i\). Thus division leaves every residue at the last grade by the linear term. This proves the asserted cutoff in this case.

For \(j>D/2\) use the split probes \(H_z\) of step~(3) of
Proposition~\ref{calcs:F2.5}. All other arguments now cancel exactly, so \(\zeta(H_{z'}/H_z)=1\). For every principal \(v\) of increment order \(w>0\) this gives
\begin{equation}\label{eq:calculation-235}
\fitmath{.86\linewidth}{\zeta(v^2)=1\quad\text{if}\quad w+D-j>t}
\end{equation}
when working with the last grade \(t\), or unconditionally if \(w+D-j>D/2\). Indeed generate \(v\) by the four pairs with differences at relative order \(\ge w-O(1)\) after scaling. The discrepancy of each ratio from the square is at order \(\ge w+D-j-O(1)\), as in the estimate following
\eqref{eq:calculation-230}. This proves \eqref{eq:calculation-235} by descent. With the unconditional bound it proves \(\zeta(v^4)=1\) for deep \(v\), but to see this for all \(v\) use the ratios themselves: their squares agree with the fourth powers through \(D/2\), since \(2(D-j)>D/2,\ v_P2>D/2\). The split comparison at \(z=0\) gives \(\zeta(s_PG)^2\zeta(1-c_0/G)=1\) with \(s_P\) the raw scale. The second factor squares to one by the same bound. This proves the fourth-power assertion on the entire field since \(G\) has odd grade and the valuation index is four.

Now \(t\le D/2\). An even last grade \(4t\) is impossible by \eqref{eq:calculation-235} at \(w=t/2\) since \(D-j>D/3\). For an odd last grade take the quadratic probes \(C\) of step~(4) of
Proposition~\ref{calcs:F2.5} at the same \(s\) just below \(D\), with \(p=\Tr C+c_0,\ n=NC\). We use scaled heights. Put \(e_s=2(D-s)\), a positive bounded strict half-integer. Choose \(h=t\) if \(t-D\) is integral and \(h=t-e_s\) otherwise. Then \(h-D\) is integral. Put \(l=2(h-D)-j\) and perturb \(C\) by \(d_C\in\pp_B^l\).
The trace ideals at \(l,l+1\) are precisely those at
\(h-D,h-D+1\) over \(P\). Thus the leading trace residue
is arbitrary. The displacement has weight at least
\(w=h-j/2>D-s\) after scaling. Its ordinary law is realized
by a line of height at most \(2(D-h)<2s-j\), so the original
test height is unchanged. Write \(p',n'\) for the resulting data. The mixed identity gives
\begin{equation*}
\fitmath{.987\linewidth}{\zeta\left(1+\frac{n'-n-(p'-p)G}
                                         {G^2-pG+n}\right)=1.}
\end{equation*}
The trace and norm bounds in Step~4 of
Proposition~\ref{calcs:F2.5} give gain at least \(2w\) on \(n'-n\), since \(h\le t\le D/2<j\). Removing \(pG\) in the denominator is harmless through \(t\) since \(2w+j/2>t\) by an increasing gap. The increment \((n'-n)/(G^2+n)\) can be removed by \eqref{eq:calculation-235}: its sum with 1 is a square through \(t\) by \eqref{eq:calculation-233}, \eqref{eq:calculation-234}, since \(t-2w=j-t+O(1)<q_0\) after dilation.
The root has increment order \(\ge w\) and \(w+D-j>t\)
by \(D>3j/2\) with increasing margin. The cross term with the trace change is above \(t\).

Thus \(\zeta\) kills \(1-(\Tr d_C)G/(G^2+n)\). If \(h=t\) this supplies every last digit. Otherwise choose two centres with norms \(n_1,n_2\)
of distinct leading residues. Multiplying the first centre
by a unit changes that residue by a square, so an unramified
enlargement suffices. Use the same \(d_C\) at both. Writing
\(U_i=1-(\Tr d_C)G/(G^2+n_i)\), we have
\[
 \frac{U_1}{U_2}-1=
 \frac{(\Tr d_C)G(n_1-n_2)}
 {(G^2+n_1)(G^2+n_2)U_2}.
\]
The factor multiplying \(\Tr d_C\) has order \(D+e_s\)
and fixed leading digit, since \(U_2\) is principal.
Thus the quotient supplies all residues at \(h+e_s=t\). In either case this contradicts the last grade. This proves \eqref{eq:calculation-232}, including the endpoint claim. The individual consequences use \eqref{eq:calculation-178}, \eqref{eq:calculation-179}, since changing \(z\) at height \(<L\) changes \(1-z/G\) by order \(>b\).
\end{proof}

\subsection{Fourth powers and cubic restriction}

\begin{proposition}[Fourth powers for the compact upper inverses]\label{calcs:F2.7}\label{calc:255vk}
Fix a common arithmetic parameter \(Y\) and two marked compact inverses \(\Pi_1,\Pi_2\) as in Proposition~\ref{calc:255vi}, with \(i_1\ge i_2,\ j<2b\). At every scalar and quadratic test the two compact answers have the same fourth power. In particular the answer at the first pair has the correct individual fourth powers for every induction from the second pair, and conversely. We do not use a fourth-power converse.
\end{proposition}
\begin{proof}
Apply the first map to both inverses. The output at
\(\Pi_1\) is \(Y\), also the output of the second map at
\(\Pi_2\). Compare the two outputs at the common input
\(\Pi_2\) by Proposition~\ref{calcs:F2.5} and
Lemma~\ref{calc:255vj}. The individual first-pair identities
therefore compare the two compact responses on all
first-field inductions. They apply also with the first field replaced by its unramified companion: the breaks \(i,j\) are unchanged. Normalize both compact presentations at the first mark. The low principal comparisons persist after the tame embeddings used in Lemma~\ref{calc:255vc}, Proposition~\ref{calc:255vd}: the common odd monic embeds, and the quotient on that monic is the norm lift. This uses the principal prescription of Proposition~\ref{calc:255ux} and the power-basis alignment of Proposition~\ref{calc:255ut}, without asserting actual restriction along every embedding. The marked fourth powers agree after lifting as well by Proposition~\ref{calc:255tb}.

Write \(t_A,t_B\) as in Lemma~\ref{calcs:F1.28}. The response to further changes of height \(p<L,\ p\le R/2\) at any low centre is identical for the two classes by Lemma~\ref{calcs:F2.6}, since it changes the odd argument by order at least \(D-p>b\). Hence \eqref{eq:calculation-215} holds at all these changes. The zero and close probes of that proof give
\begin{equation}\label{eq:calculation-236}
\fitmath{.86\linewidth}{t_A,t_B\ge\min(L,R/2).}
\end{equation}
If \(R/2<L\) this is strict by the quarter grades. In this case take the identical recursive presentation as in Proposition~\ref{calcs:F1.29}. The fourth power of the field-label quotient kills the elements \eqref{eq:calculation-216} by the fourth-power comparison, including the companion comparisons at the original field. It kills the ground and the recursive grade. The entire four-centre separation there now gives triviality on principal units, and the absolute mark gives triviality on the entire field. Every compact comparison follows from Proposition~\ref{calc:255va}, \eqref{calc:257b}, since at fixed coefficient the field actions are the only changes.

\proofstep{1}{Correction at the absolute ramification bound}\hypertarget{proofstep:6570817}{}  Suppose \(R/2>L\). We use only \eqref{eq:calculation-236} here, including
its possible equality case. Put \(c=\min(t_A,t_B)\). The correct estimates without a prior strictness assertion are
\begin{equation}\label{eq:calculation-237}
\fitmath{.86\linewidth}{c\ge L,\qquad c+4e_F\ge m,\qquad
 2c+2e_F>m,\qquad 4c>m .}
\end{equation}
Indeed \(m=L+2i,\ L\ge i,\ i\le2e_F\). In the third estimate the lower bound for the surplus is \((L-i)+(2e_F-i)\). Both terms can vanish only at \(m=6e_F\), which is even. The last surplus is at least \(3L-2i>0\). The second estimate can be an equality only for \(c=L,\ i=2e_F\). An infinite \(c\) gives the common coefficient case.

Here is why equality suffices. We use \(v=2v_F\) on all extensions, so \(v|_D=v_D/2\) and \(v|_E=v_E\) for the totally ramified quadratic \(E\). For \(v(x)\ge L\), the four terms of \((1+x)^4-1\) have respective orders at least
\(L+4e_F,\qquad 2L+2e_F,\qquad 3L+4e_F,\qquad 4L.\)
Only the first can have order \(m\). In a totally ramified extension \(B/F\) of even degree the trace of any integral element lies in \(\pp_F\). Indeed reduction of the multiplication trace along the successive residue lines of \(\OO_B/\pp_F\OO_B\) gives \([B:F]\) times the residue. Thus a field character ordinary with coefficient of order \(-m\) on this scale is trivial at order at least \(m\), provided the ordinary subgroup includes that grade. For the quartic coefficient \(\beta\) this is grade \(2m\) in \(D\), contained in the ordinary group of grade \(m+1\). For a minimizing quadratic coefficient it is grade \(m\), contained in the ordinary group of grade \((m+1)/2\). This argument uses only field increments. A general integral matrix need not have trace in \(\pp_F\).

\proofstep{2}{Fourth powers on the two algebras}\hypertarget{proofstep:6572754}{}  We use the four coordinates \(1,b_*,y,b_*y\) of \eqref{calc:254a}, where \(b_*=\varpi^a\beta,\ y=f(b_*)/\varpi\) in each algebra. Identify them linearly with the given weights in \(E\)-orders. Products and inverses correspond through relative errors of order \(\ge c\). Indeed reduction of \(b_*^2\) is unchanged, and the only changed reduction \(y^2={\sf A}(b_*)+{\sf B}(b_*)y\) has precisely this bound. For example multiplication by \(b_*\) on the last column uses \(\varpi y^2\) and multiplication by \(y\) there uses the product of \(b_*\) with \(y^2\). These two matrix calculations and the valuation basis prove the product estimate; inversion follows by multiplying back. By \eqref{eq:calculation-237} a fourth power of a relative error has increment of order at least \(m\), hence both quartic field labels kill it by the trace calculation. Their fourth-power quotient \(\Xi\) on the identified arguments is consequently a genuine character of the first field, trivial on ground elements and on increments of order \(\ge c\). In fact it kills all increments of order at least \(L\), including the endpoint \(i=2e_F\), by the same calculation. On principal units its tame lift is the norm lift: computing the norm as a product of conjugates commutes with the coordinate identification to the same relative precision. One can take Galois tame towers as in Proposition~\ref{calcs:F1.29}.

For a minimizing test the ratio of \(f_{\beta_1}(\gamma_w), f_{\beta_2}(\gamma_w)\) has increment of order \(\ge c\) by \eqref{calc:254a}, since \(f(z_w)/\varpi\) has order \(>\delta/2\). Thus the fourth power of its test action vanishes in the quotient by \eqref{eq:calculation-237}. The cubic coefficient of \(\Phi\) changes by \(-\varpi\Delta{\sf B}_1\), so the trace of \(\beta\) changes at doubled order at least \(-m+\delta/2+c\). In a fourth power of the phase this gains \(4e_F\), giving strictly positive order even at equality in \eqref{eq:calculation-237}. Consequently the fourth powers at the first-field probes force
\begin{equation*}
\fitmath{.987\linewidth}{\Xi(1-Q_w(b_*)/y)=1,\qquad
                          \Xi(g(\beta))=1}
\end{equation*}
by \eqref{eq:calculation-210} and the absolute mark, where \(g\) is the mark monic in the original scale. These arguments correspond under the linear identification to the required relative precision, by the product estimate. The last possible principal grade of \(\Xi\) is \(\le2L<R\) in integral quartic grades. We apply the four-centre proof of Proposition~\ref{calcs:F1.29} to \(\Xi\); here \(4b>2L\), so no endpoint test is needed. The displayed absolute argument has odd valuation. This proves \(\Xi=1\) and the fourth-power comparison at every minimizing test.

\proofstep{3}{Resultant bounds for the remaining tests}\hypertarget{proofstep:6575518}{}  In \eqref{eq:calculation-211} the field argument is a polynomial of degree at most two in \(\beta\), hence corresponds exactly in the four coordinates. We use that formula per test, i.e. the individual compact resultant before multiplication. The trace change is killed as above. For a testing coefficient \(C\) of full depth \(t\) put \(z_C=\varpi^a C,\ y_C=f(z_C)/\varpi\), using twice the ground valuation. At \(t=m/2\) away from the minimum the order of \(y_C\) is \(<\delta/2\), and \(y_C^2\) dominates in \eqref{calc:254a}. At \(t<m/2\) it is a unit. Thus the quartic-value ratio at \(C\) has increment of order at least \(c\) in either case. For \(2t>m\), put \(l=m-2t<0\). Now \(z_C\) has order \(1+l\), \(y_C\) order \(2l\). The affine differences lose at most \(-l\) in order on evaluation, and the denominator after division by \(\varpi^2\) has order \(4l\). More precisely, the two terms from \(\Delta{\sf A}\) and \(\Delta{\sf B}\,y_C\) in the ratio have orders at least \(\delta+c-3l\) and \(\delta/2+c-l\), respectively. Both strictly exceed \(c-l\), so the fourth power of the error has order strictly greater than \(m-l=2t\). At \(2t=m\) away from the minimum the two gains are at least \(c+\delta-2v(y_C)\) and \(c+\delta/2-v(y_C)\), again strictly greater than \(c\). For \(2t<m\) even the weak bound \(m\) suffices. Thus the test action is trivial in all three cases, including a scalar shift by the norm. For a scalar input the very same argument uses \eqref{calc:257b}, and the convention \(C=0\) works at height zero. This proves the asserted fourth powers.

\proofstep{4}{Comparisons at a fixed induced mark}\hypertarget{proofstep:6577123}{}  In particular, choose a minimizing induced mark with largest least inducing break \(i\) among such marks. For a distinct pair let \(j_1\) be the product break
on the first field. If \(2b>i\) we have \(j_1\le i<2b\).
If \(L>i\), the conjugate-ratio argument at the start of the
proof of Proposition~\ref{calc:255vi} gives \(j_1<2b\),
since \(j_1\le i<L\). In the remaining situation \(L=i,\ 2b<i\) put
\(j=\lfloor2b\rfloor\). Then \(u=2i+2j+1\) and \(j<i\).
Proposition~\ref{calcs:F3.11} applies on either side of \(u=m\).
It gives all minimizing tests on the fields with characters
\(\kappa_1\xi\), \(\Sw\xi\le j\).
These presentations have least break \(i\): a second inducing field of smaller break would fix the two constituents separately after restriction, since its character has height \(<i=L\) there, which is impossible. Thus every minimizing test in this situation has a presentation for which the fourth-power comparison applies. This argument does not identify the two maps obtained from distinct presentations at a projective collision.
\end{proof}

\begin{proposition}[Cubic restriction at a fixed inducing pair]\label{calcs:F2.8}\label{calc:255vl}
For the two nonsplit maps with an induced mark the compatibility of Lemma~\ref{calc:255ve} also holds for a tame cubic \(J/F\), including a nonnormal cubic. We use the relative restriction for \(u<m\) and the embedded coefficient with unsigned norm label on the quartic for \(m\le u<2m\). Keep the fields \(P J,P' J\). In particular for \(m\le u<2m\) the fourth-power comparison at the minimum covers primitive quadratic probes too. Here we are assuming a ground induced minimizing mark; this does not descend a construction from a primitive mark alone.
\end{proposition}
\begin{proof}
\proofstep{1}{The power rule at the minimum}\hypertarget{proofstep:6579169}{}  Let \(\epsilon\) be the uniformizer value of the determinant of the cubic permutation representation, hence 1 in the cyclic case and \(-1\) for the nonnormal cubic. For each ground minimizing \(Q\) the arithmetic and compact values over \(J\) are respectively
\begin{equation}\label{eq:calculation-238}
\fitmath{.86\linewidth}{\epsilon J_Y(Q)^3,\qquad
                          \epsilon J_\Pi(Q)^3 .}
\end{equation}
The arithmetic statement follows by tame permutation minus its degree as in Lemma~\ref{calcs:F5.3}, since there is no tame summand and the pair Swan is odd. Indeed the tame determinant is unramified, the rank contribution is even and the induction constant to power eight is one. In general for an odd quadratic standard of Swan \(m\) the same extra sign occurs: the rank-two induction constant is one after squaring since the determinant is unramified. A true lifted odd quadratic label is the norm label times the unramified character of value \(\epsilon\) on its field. On principal units this follows from \eqref{calc:287a} and the unramified lifting argument of \eqref{calc:287c} (the cyclic proof there uses only the odd norm power and tame leading class, so applies also to the unramified cubic). On ground elements it follows by the determinant, and at the coefficient by the standard power just verified. Its odd valuation determines the remaining bit.

For \(u<m\), \eqref{calc:267a} gives \eqref{eq:calculation-238}: the two testing label signs cancel in their quotient and the relative odd standard contributes the one sign. For \(u\ge m\), use \eqref{calc:262a} with the initial mark and \eqref{eq:calculation-210} for the normalized representative of \(Q\). The lift of this representative remains normalized: on the required grades the trace rounds into the original agreement group, and each product of two increments has the additional displacement gain in comparing the two quadratic laws, as in Proposition~\ref{calc:255vb}. This norm calculation is valid in a normal closure, without requiring the cubic itself to be normal. The unscaled coefficient polynomials are unchanged, and the full recursive prescription on the lifted quartic follows by the first norm expansion of Proposition~\ref{calc:255tb}. The test evaluation is at odd valuation and therefore gives exactly the extra \(\epsilon\); those signs cancel in the normalized quotient. This proves \eqref{eq:calculation-238} on the same lifted quartic for every such test.

\proofstep{2}{Descent over a cyclic cubic}\hypertarget{proofstep:6581678}{} Suppose first that \(J/F\) is cyclic.  The answer constructed over \(J\) is invariant by fixed-pair uniqueness. An intertwiner for a lift of a generator of the cyclic group can be rescaled so that its cube is the action of the cube of that lift, by Schur's lemma. Of the three resulting extensions exactly one, say \(Y_0\), has the prescribed determinant, since their determinants differ by fourth powers of the cubic characters. It has the required minimizing conductor at the ground mark by tame scaling. We prove \(Y_0=Y\) without assuming that cube roots of arbitrary scalar factors are unique.

Over \(P\) write \(Z_0,Z\) for the two shifted odd quartics. At every scalar change of height \(<D\) their standard roots have identical cubes: apply \eqref{eq:calculation-238} and fixed-field agreement to the corresponding induction. This holds also over all sufficiently large cofinal scalings of Lemma~\ref{calcs:F1.30}, with the embedded polynomials and principal norm labels. Indeed the towers there can be taken simultaneously over \(F,J\): for the unramified cubic the order of \(q^3\) is the same large prime as that of \(q\), and for the totally ramified cubic use compatible prime-to-three roots of a uniformizer. In the latter case a choice of ground uniformizer giving the tame cubic can be made first. The residue primes can satisfy both size requirements. Thus the restrictions of both constructions are the ones used for \eqref{eq:calculation-238} at the enlarged ground, by Lemma~\ref{calcs:F1.30} and transitivity of the compact norm prescriptions.

Apply steps~(1) and~(2) of Lemma~\ref{calcs:F4.12}
with rank four and odd power three. These steps use only the
ordinary scalar formula, the embedded coefficients and the
principal norm labels. We have the common determinant over
\(P\), and the odd Swan \(2L+u\) is at least nine in the
present range. Interpolation uses five nonzero unit directions
including the constant column. Thus \(Z_0=Z\). Repeat over
the companion. The two possible nontrivial twisting characters
differ by the unramified quadratic, which cannot fix a
wild-irreducible representation. Hence \(Y_0=Y\).

\proofstep{3}{Descent over a nonnormal cubic}\hypertarget{proofstep:6584592}{} Suppose now that \(J/F\) is nonnormal.  Let \(F_2/F\) be unramified quadratic. Then \(JF_2/F_2\) is cyclic and the companion fields merge after this unramified change. Over \(F_2\) the construction at \(PF_2\) gives the prescribed restriction on that field by Proposition~\ref{calc:255ur}, Proposition~\ref{calcs:F1.27}; choose its own companion there. We apply the cyclic result to this map. Conversely use Proposition~\ref{calcs:F1.18}, Proposition~\ref{calcs:F1.27} over \(J\) for its unramified quadratic step. The two compact inputs over \(JF_2\) agree by
transitivity of the unsigned quartic norm in the upper case
and by actual relative restriction in the lower case.
For the true odd quadratic test the valuation signs in
Proposition~\ref{prop:tamelabel} compose as follows. A sign
from the first step pulls back to its power by the residue
degree of the second step. Through \(J\) the total sign
on a uniformizer is \((-1)^2(-1)=-1\), and through \(F_2\)
it is \((-1)^1(+1)=-1\). The same check applies on the
relative quadratic in the lower case. The sign calculation uses only the
fixed presentation, independently of the choice of companion
over \(F_2\). Thus on \(W_{PJF_2}\) the constructed and
restricted arithmetic inputs agree.

Write \(\kappa=\kappa_{PJ/J}\) and let \(\zeta_J\) be the
unramified quadratic character of \(J\). As the common
restriction is wild-irreducible, its intertwining line shows
that the inputs over \(J\) differ by a character of
\(\Gal(PJF_2/J)\). This is a biquadratic group. Write the
character as \(\kappa^a\zeta_J^b\), with \(a,b\in\{0,1\}\).
For the lifted mark \(T_J\) and lifted companion \(T'_J\)
of \eqref{calc:306a} one has
\[
 T_J\kappa\simeq T_J,\qquad
 T'_J\kappa\simeq T'_J\zeta_J .
\]
Both pair Swans are \(3(2m+u)\), odd, so an unramified
quadratic twist changes each signed value by \(-1\).
The ratios for the two tests are therefore \((-1)^b\)
and \((-1)^{a+b}\). Both equal one by the fixed-pair
identities and \eqref{eq:calculation-238}, whose common
permutation sign cancels. Hence \(a=b=0\).

\proofstep{4}{Primitive probes}\hypertarget{proofstep:6585666}{}  Let \(m\le u<2m\). For a minimizing primitive \(Q\) take the tame cubic making it induced, as in the projective calculation at the start of the proof of Proposition~\ref{calcs:D1.52}. Use scaled letters over the cubic. The single projective break of \(Q\) there is \(m/3\), so \(2(m-2m/3)<u\). The original mark still has least break \(i\) in its lifted presentation. A smaller quadratic self-twist would restrict nontrivially with height \(<i\le L\) and could neither fix nor interchange the two constituents.

We detail the range of the mixed comparison needed here, since Proposition~\ref{calcs:F2.2} was stated with \(m>4e_F\). For the fixed pairs of Proposition~\ref{calcs:F1.29} its proof gives \eqref{eq:calculation-219} also without this size bound. Indeed \(i_a\le m/3,\ \delta/4<i_a\) give \(D_a-j_a=m-\delta/4-i_{3-a}-i_3>0\). The mixed height is strictly half-integral. Thus the two strict gaps used for the split comparisons grow under the towers of Lemma~\ref{calcs:F2.1}. The upper deformation in step~(4) uses only the positive displacement surplus over \(\nu\) after scaling and \(2r+v>m\), including the common-group calculation at \(u=m\). The interpolation and annular bounds in steps~(5)--(6) then apply with the same fixed losses. The restoration and descent in step~(7) use only positive slopes and the two coprime degrees. In particular this calculation uses the fixed-pair lifts before any comparison at a primitive mark.

For different pairs place the larger break first. In the notation of Proposition~\ref{calcs:F2.5}, \(j\le i\le L,\ j<v_P(2)\) by its first paragraph. When \(j<2b\) these give \(D>3j/2\), and the coefficient and label arguments there and in Lemma~\ref{calcs:F2.6} apply. In particular when \(j>D/2\) one has \(v_P(2)\ge i>D/2\) for the square calculation. The fourth-power estimates \eqref{eq:calculation-237} use only \(L\ge i,\ i\le2e_F\) and odd \(m\). This gives the comparison of Proposition~\ref{calc:255vk} in the required range. If \(j\ge2b\), its final paragraph gives a presentation of the other mark with product break \(<2b\), keeping the original mark first in the tie \(L=i\). For the same pair use the individual comparison directly. Thus the ground discrepancy \(D_Q=J_Y(Q)/J_\Pi(Q)\) satisfies \(D_Q^{12}=1\) by \eqref{eq:calculation-238}.

To remove the cube use \(Q\kappa\), where \(\kappa=\kappa_{P/F}\). This is also minimizing. The arithmetic tensor \(YQ^\vee\) is isoclinic of slope \((2m+u)/8=(L+i+b)/2>i\). Indeed after cubic restriction it is induced from an irreducible odd quartic by \eqref{calc:253c}; it cannot split into the two extensions of an invariant quartic, since those would have the same Swan and the total is odd. Hence the ground tensor is irreducible. The arithmetic ratio on twisting by \(\kappa\) is two-primary by \cite[4.2]{DeligneHenniart} for the lower virtual input \(\kappa-1\), whose determinant is quadratic.

The compact ratio is two-primary as well. In \eqref{eq:calculation-210} the quartic principal arguments are units with leading digit one. The two tests have identical determinants. The two quadratic labels therefore have the same tame and unramified parts in the following sense: remove a common ground character by norm so that their restrictions to the ground have two-power order, possible by squaring on the odd residue units and by choosing the uniformizer value. Each remaining field label has two-power order, by the valuation index two. The common removed character cancels since the two norms of \(f_\beta(\gamma_Q)\) have the same valuation and leading digit. Indeed in the scaled equation the unique leading term is \(-{\sf A}\) in both cases, and the two quadratic uniformizers have the same leading square by the positive displacement. Thus the ratio of the two norms is principal. The additive terms are two-primary. By Proposition~\ref{calcs:F1.26}, \(D_{Q\kappa}=D_Q^{-1}\), so \(D_Q^2\) is two-primary, proving \(D_Q^4=1\). This completes the fourth-power assertion at every minimizing test with a ground induced mark. For \(u<m\) the minimizing tests already have the presentations of \eqref{calc:306l} and their squares agree by Lemma~\ref{calc:255vh}.
\end{proof}

\subsection{Projective separation and signed variation}

\begin{proposition}[Comparison at the three projective fields]\label{calcs:F2.9}\label{calc:255vm}
At a mark \(T\) induced from the three distinct quadratic fields \(P_1,P_2,P_3\) of break \(i=m/3\), put \(L=i,\ D=i+b,\ 0<b<i\), with \(m>4e_F\) and \(2i<u<2m\). Fix the compact input and compare the arithmetic
outputs for the pairs at \(P_1,P_2\). Write \(T=\Ind_{P_1/F}\chi\).
At tests \(\Ind_{P_1/F}(\chi\alpha)\) the individual roots
agree for \(\Sw\alpha\le i\). For every \(\Sw\alpha<D\)
the two answers have the same signed variation under
\(\alpha\mapsto\alpha\beta\) for \(\Sw\beta<i\).
These statements persist in the cofinal towers of
Lemma~\ref{calc:255ve} and under every permutation of the fields.
\end{proposition}
\begin{proof}
Fix the compact input and compare its two answers at \(P_1,P_2\). Write \(T=\Ind_{P_1/F}\chi\), let \(\sigma\) be the nonidentity automorphism, and denote the three quadratic characters by \(\kappa_a\). We have \(\chi^\sigma/\chi=\kappa_2|_{W_{P_1}}\), since twisting by \(\kappa_2\) interchanges the two constituents. For any character \(\alpha\) of \(P_1^\times\) of height \(h<D\), put \(Q=\Ind(\chi\alpha)\). This is a minimizing test: the two Mackey heights are at most \(\max(i,h)\) and its sum of heights plus \(2i\) is \(<m+R\), where \(R=i+2b\). The inducing height \(2i\) is unchanged.

The character \(\rho=\alpha^\sigma/\alpha\) comes from a quadratic ground character \(\xi\), allowing the trivial character, with height at most \(\max(0,h-i)\). Indeed \(\sigma x/x\in U_{P_1}^i\) for all nonzero \(x\), and squaring there lands in \(U_{P_1}^{2i}\) since \(v_{P_1}(2)\ge i\). Thus \(\rho^2=1\). It kills norm-one elements by Hilbert 90 and is trivial on \(F^\times\), so the resulting character on norms kills every ground square. Set \(k=1+\max(0,h-i)\le i\). The character \(\rho\) kills \(U_{P_1}^k\) by the displacement bound. The inverse image of \(U_F^k\) under the norm is contained in \(U_{P_1}^k\): the residue norm is squaring and at each positive grade \(r<k\) the trace term has order \(>r\) while the norm of the increment has order \(r\). Thus one extends on the binary vector space \(F^\times/(F^{\times2}U_F^k)\). This proves the claim with its height bound.

Consequently \(Q\) is also induced from the field for \(\kappa_2\xi\), of break \(i\), since that twist interchanges its constituents over \(P_1\). In particular the ratio has height \(i\), proving irreducibility and excluding a self-twist of smaller positive break. If \(h\le i\), this is \(P_2\) or its unramified companion. Thus the two answers have identical individual roots throughout the first field's changes of height \(\le i\).

For every \(h<D\), a further change by \(\beta\) of height \(p<i\) is a scalar twist by a ground character of height \(<i\). In fact \(\beta\) kills norm-one elements by Hilbert 90, and the same inverse-image argument with \(k=1+p\) extends it on \(F^\times/U_F^k\), with arbitrary complex values. On the alternate field of break \(i\) the pullback still has height \(<i\) by the trace and norm bounds. Both tests therefore use this same alternate field. Its difference from \(P_2\) has break \(j\le\max(0,h-i)<b\). If it is outside the original pair, apply Lemma~\ref{calcs:F2.3} for \(u<m\) or Lemma~\ref{calcs:F2.6} for \(u\ge m\) to these two maps at the common compact input, using the alternate field first. The shifted heights are \(<D\) by the same pair-Swan bound. The label quotient is unchanged since \(4(D-p)>4b>2j\). This proves equality of the signed variations of the original two answers also at all these centres. All arguments persist in the cofinal lifts of Lemma~\ref{calc:255ve}.

The construction is symmetric in the three projective fields.
\end{proof}

\begin{lemma}[Separation at a projective triple]\label{calcs:F2.10}
We use a minimizing \(T\) with three projective inducing fields
of break \(i\), where \(m=3i,\ L=i,\ 2i<u<2m,\ m>4e_F\).
Put \(D=i+b,\ R=i+2b,\ B_0=4b\), with \(0<b<i\).
At a fixed pair \(P,P'\), the tests of distance \(\le i\)
are precisely the two inducing balls of height \(\le i\),
by \eqref{calc:306a} and the count in
Proposition~\ref{calc:255vd} or \eqref{calc:306l},
since \(i<a\).
We give the separation argument for these comparison data.
Over a first field \(P\), suppose two answers have the same
centre, exact roots for inducing changes of height \(\le i\),
and signed variations under further changes of height \(<i\)
at every minimizing first-field centre. Require these data
also in the cofinal towers of Lemma~\ref{calc:255ve}.
Their odd shifted types have a common monic; in its field
\(K=P[G]\) the full label quotient satisfies
\begin{equation}\label{eq:calculation-239}
\fitmath{.86\linewidth}{\zeta|_{P^\times\langle G\rangle U_K^{B_0}}=1.}
\end{equation}
\end{lemma}
\begin{proof}
Indeed a low change with midpoint \(z\) can be varied through
heights \(\le D/2<i\). The normalized odd scalar formula makes
the monic ratio trivial modulo \(U_P^{>D/2}\), including its
tame variation. Interpolate at four points of height
\(\lfloor D\rfloor\) by Proposition~\ref{calc:255uw} and
descend to obtain the common monic. The centre gives
\(\zeta|_{P^\times}=1\), and the absolute mark gives
\(\zeta(s_PG)=1\).
The variations kill \(U_K^{B_0+1}\): at every centre of
height \(<D\), the quotients of \(1-z/G\) under changes of
height \(<i\) are killed. Generate any embedded increment of
\(P\)-order \(w>b\) by the four pairs of
Proposition~\ref{calc:255un}, whose relative changes have
order \(\ge w-O(1)\) after scaling. The inducing changes
therefore have height \(<i\) with increasing margin. Extend
their prescribed ordinary laws; changes beyond the ordinary
cutoff can be truncated, since their argument error is above
\(D/2\). Descend by the norm lift. Finally the original
height-\(i\) changes give every residue at grade \(B_0\)
and have equal absolute roots. This proves \eqref{eq:calculation-239}, including
its endpoint.

\proofstep{1}{The compact cutoff from first-field variations}\hypertarget{proofstep:6595714}{} 
Suppose two compact inverses have identical first-field
variations below \(i\) and \(R/2<i\). They have a common
coefficient by \eqref{eq:calculation-194} below \(m\)
or \eqref{eq:calculation-212} above it, since every
variation through \(R/2\) is available.
For \(u<m\) use the two-centre calculation of Step~3 of
Proposition~\ref{calcs:F1.20}. If the last principal grade
\(h\) were \(>B_0\), then \(h<R\) by the common ordinary
law. At the largest odd \(t\le h\) after odd scaling the
distance \(s=(u-t)/2\) satisfies \(R/2<s<i\).
Thus each tested fraction there is obtained from a variation
of height \(s<i\) at its own centre. For \(t=h\) these
fractions give the whole last digit. For \(t=h-1\), take
two centres of distinct grade-one digits and equal leading
numerator digit. The numerator difference has grade at least
\(t+2\) by odd parity, giving every digit at grade \(h\) in
the quotient. This proves the cutoff on \(U_{E[g]}^{B_0+1}\)
without requiring the individual values at the centres. For \(u\ge m\), the case \(h_\zeta>B_0\)
of Proposition~\ref{calc:255vd} gives the same cutoff:
its argument uses only differences of inducing height
\(<L=i\). The scaled probes use the aligned monic and
normed principal labels, as in that proof. Neither cutoff
uses a ground central restriction or the other two projective
fields. For a further change of distance \(p<i\) one can keep the
same midpoint or normalized polynomial if \(p\le R/2\).
Otherwise the relative argument increment has grade
\(u-2p>B_0\) by \eqref{calc:267a} below \(m\) and
\eqref{eq:calculation-213} for \(u\ge m\). Thus its signed
variation is unchanged.
\end{proof}

\begin{proposition}[Signed variation on the minimizing locus]\label{calcs:F2.11}\label{calc:255vn}
For \(2L<u<2m\) with a fixed induced mark, the remaining individual discrepancies on the minimizing set are constant on every ball
\begin{equation}\label{eq:calculation-240}
\fitmath{.86\linewidth}{S(Q,Q')<m+m/3 .}
\end{equation}
Equivalently the signed quotient at \(Q',Q\) is correct whenever \eqref{eq:calculation-240} holds. There is no projective-type condition on the pair in \eqref{eq:calculation-240}.
\end{proposition}
\begin{proof}
First take \(Q\) induced with least break \(i_Q\). Then
\[
 m/3\le L_Q=m-2i_Q<R=u/2 .
\]
Indeed if \(R<L_Q\), the distance of the original mark from \(Q\) is \(<L_Q\) by \eqref{eq:ball}. The first case of Proposition~\ref{calcs:F3.11} then presents the original mark over the inducing field of \(Q\), giving \(i\le i_Q\) and \(R>L\ge L_Q\), a contradiction. Equality is excluded by parity. Thus both fixed-pair maps are available.
A change of distance \(p<m/3\) is an inducing change from that field of height \(\le p\), using zero for nonpositive distance. This follows from Mackey and the compact count as in Proposition~\ref{calc:255ut}, since \(p<a\); it includes unramified and tame changes. For \(u<m\) use the presentations of \eqref{calc:306l} and the calculation of Lemma~\ref{calc:255vg}. Its use here also covers \(m\le4e_F\). Indeed the mixed comparison as in step~(4) of Proposition~\ref{calcs:F2.8} now uses the lower deformation \(Y\mapsto Y-X\), valid since the height of \(X\) is strictly below \(R\) and \(R<m/2\). The two norm correction terms have increasing positive relative order after dilation. The remaining bounds for the mixed probes and squares follow from \(j<2b,\ 4b<L<2i,\ v_P(2)\ge i\), giving \(D>5j/2\). Thus the ratios on this field change trivially since \(4(D-p)>4b>2j\). For \(m\le u<2m\) use the upper comparison justified in that same step and take the two compact inverses at fixed \(Y\), one at the original field and one at this testing field. We use the larger break \(i\) first in Proposition~\ref{calc:255vk}. If the exceptional collision occurs use the alternate weak presentation in the last paragraph there, which still works for both tests. For a common pair there is nothing to prove.

For \(R/2>L=m-2i\) the two compact quartic values at the normalized test agree through relative orders \(<L\) by \eqref{eq:calculation-236}, and the variation is just the common compact label change of height \(p<L\). For \(R/2<L\) the recursive coefficient is the same. The field quotient kills grades \(>4b\) by the \(h_\zeta>4b\) part of Proposition~\ref{calc:255vd}, applied using the signed variation for inducing changes below \(L\) in Lemma~\ref{calc:255vj}. The pairs of close centres are used as in step~(1)
of the proof of Lemma~\ref{calcs:F2.10}. This part of Proposition~\ref{calcs:F1.29} requires \(R/2<L\), not \(L=i\). For \(p\le R/2\) the same normalized polynomial works at
\(Q',Q\), so the field argument is unchanged. For \(p>R/2\)
the increment of the argument ratio has grade \(u-2p>4b\).
Indeed Step~1 of Lemma~\ref{calc:255vc} identifies the
difference of the normalized affine displacements at order
\(m-p\). This step uses only their common normalized law and
their mutual distance. Dividing the difference by \(y\) gives
grade \(2(m-p)-\delta=u-2p\). Thus all these variations agree. For primitive \(Q\), apply Proposition~\ref{calc:255vl} over its cubic. The discrepancy of the variation cubes to one and has fourth power one over the ground field. This proves \eqref{eq:calculation-240}.

\proofstep{1}{Minimizing powers at the fixed pair}\hypertarget{proofstep:6599427}{}  At the projective triple
of Lemma~\ref{calcs:F2.10}, the individual minimizing \(n\)-th powers are correct,
where \(n=2\) if \(2b<i\) and \(n=4\) if \(2b>i\).

The fourth powers follow from Proposition~\ref{calc:255vk}, Proposition~\ref{calc:255vl}, and the lower squares from Lemma~\ref{calc:255vh}. Only the square when \(2b<i\) for \(m\le u<2m\) needs explanation. All minimizing tests have weak presentations by Proposition~\ref{calcs:F2.7}. Over a weak field the comparison of the two outputs of a common compact input has \(\zeta\) killed from grade \(4b\) inclusive, by Lemma~\ref{calcs:F2.6} since \(j<i\). The split probes of \eqref{eq:calculation-230} now directly give the square: the shift \(c_0\) costs relative order \(D-j>b\). Thus the quotient kills the squares of all low factors. Four-pair generation after scaling gives the assertion on all principal units. The split probe at zero gives \(\zeta(s_PG)^2=1\) as well. This proves all the minimizing squares. The signed variations follow from \eqref{eq:calculation-240}.
\end{proof}

\section{Primitive marks and descent through a cubic extension}\label{sec:end-F2}\runningguide{Part \thepart\quad\S\thesection\qquad Primitive marks and descent through a cubic extension}

For a primitive minimizing test we first pass to a tame cubic
extension. The construction over the extension must be independent
of the choice of inducing field before it can descend. We prove
this independence and then return to the inverse at the original
presentation.

\subsection{Cubic descent and injectivity}

\begin{proposition}[Primitive descent through a cyclic cubic]\label{calcs:F2.12}\label{calc:255vo}
Suppose \(m>4e_F\) and the minimizing mark \(T\) is primitive, with cyclic tame cubic \(J/F\) killing the permutation of its three wild projective lines. Put \(r=e(J/F)\). After restriction the three fields have break \(i=rm/3\) by \eqref{calc:129a}. Suppose \(u>2m/3\), so the marked situation over \(J\) is Proposition~\ref{calc:255vm}. For either a given compact class or a given arithmetic class there exists a class on the other side, with the given centre and conductors, satisfying on the ground field
\begin{equation}\label{eq:calculation-241}
\fitmath{.86\linewidth}{\begin{array}{ll}
  J_Y(Q)=J_\Pi(Q) & S(T,Q)\le 4m/3,\\
  J_Y(Q')/J_Y(Q)=J_\Pi(Q')/J_\Pi(Q)
                   & Q,Q'\text{ minimizing},\quad S(Q,Q')<4m/3,\\
  J_Y(Q)^n=J_\Pi(Q)^n & Q\text{ minimizing},
 \end{array}}
\end{equation}
where \(n=2\) if \(u<4m/3\), \(n=4\) otherwise. Neither threshold on \(u\) can be an equality by oddness. The canonical projective map supplies a class in each direction.
\end{proposition}
\begin{proof}
\proofstep{1}{The canonical invariant image}\hypertarget{proofstep:6601731}{}  First use Proposition~\ref{calc:255vr} at the inducing
scale. Its proof starts with the induced bijections of
Propositions~\ref{calcs:F1.20} and~\ref{calcs:F1.29}, uses
Proposition~\ref{calcs:F2.9} and Lemma~\ref{calcs:F2.10}
there and in the towers of Lemma~\ref{calcs:F1.30}, and
separates the remaining labels by common scalar twists.
All three fields are then present. The only required
compatibility in those towers is at a fixed induced pair.

Lift the given input to \(J\) by arithmetic restriction
or by the compact prescription in step~(1) of the proof of
Proposition~\ref{calc:255vl}. The power calculation in that
step uses the test labels and the relative restriction
or the upper norm label separately. It applies before
any ground correspondence at the primitive mark is defined.
Here \(m'=rm,\ u'=ru,\ e_J=re_F\), so \(m'>4e_J\) and
\(2i<u'<2m'\) with \(i=m'/3\). The odd marked conductor
remains minimizing by \eqref{calc:249a} on the arithmetic
side and by the lifted marked presentation on the compact
side. We apply the common projective map or its inverse.
Transport of the fixed pairs and equality of their maps make
this operation Galois-equivariant: the order-three action
permutes the three fields and their companions. The image of
the invariant input is therefore invariant. It has the exact
marked ball and all powers and signed variations proved in
Proposition~\ref{calc:255vm}, Proposition~\ref{calc:255vn}.

The invariant arithmetic image descends with the required centre by cyclic descent and the fourth-power bijection on characters of the cyclic quotient. Wild irreducibility persists and the mark conductor follows by tame scaling. For an invariant compact image with \(m\le u<2m\), use
the inverse of the norm-label bijection of
Lemma~\ref{lem:marked-presentation-descent}(1) for the normalized
cyclic cubic. The full lifted mark and centre
\(\omega\circ N_{J/F}\) give a unique descent at the prescribed
ground mark and centre.
For \(u<m\) take its relative quadratic of \eqref{calc:269b} at the lifted mark. The relative parameter is invariant and extends over \(E\) by cyclic descent. Its determinant on ground scalars must give the prescribed ground centre relative to the mark. The possible error is a character trivial on the norms from \(J\), by \eqref{calc:258a}; it is removed uniquely by twisting the extension by a character of the cubic quotient over \(E\). Indeed the restriction of these characters to \(F^\times\) is the square on the corresponding cubic quotient characters by \(N_{E/F}\), and the determinant adds another square. The relative Swan and the mark descend by the odd scaling. All these operations are finite choices and field calculations.

\proofstep{2}{Descent of the individual powers}\hypertarget{proofstep:6603496}{}  The first formula of Proposition~\ref{calcs:F2.8} for cyclic restriction and its compact calculation give the cube law. Thus at any minimizing \(Q\) the ground discrepancy has order dividing \(3n\). We give the removal of the factor three since the ground mark need not give a quadratic partner on \(F\).

First, \(YQ^\vee\) is wild-irreducible. This can be checked after restriction to \(J\). The tensor with \(T^\vee\) there is irreducible of odd Swan as in Proposition~\ref{calcs:F2.8}. The breaks of \(QT^\vee\) are strictly smaller than its slope: over a projective field of \(T\) the shifted test has all breaks \(<D\) by Proposition~\ref{calc:255uo}, Proposition~\ref{calc:255va}, and induction gives the stated strict bound since \(D>i\). Thus on the top group and beyond, \(Q,T\) act by the same scalars. The tensor with \(Q^\vee\) has the same single slope of denominator eight. Integrality of Swan gives irreducibility, and a proper decomposition on wild inertia is impossible: the number of distinct wild constituents divides eight, tame inertia has odd image on them and Frobenius acts transitively, so multiple constituents would give induction from an unramified extension of even degree and even Swan. A nontrivial multiplicity also contradicts oddness by the Swan formula.

The discrepancy is unchanged by every tame and unramified scalar twist on either input. For this assertion use all tame twists over \(J\) of the tested quadratic. They remain minimizing, so the discrepancy there is unchanged: its variation on residue characters has odd order by the tame twisting-class law and the compact character evaluation, and divides \(n\). Unramified variation agrees by conductors. In the compact formula the tame argument in the positive test convention is \(N_{E_Q/F} f_\beta(\gamma_Q)\) by \eqref{calc:262a}; the normalized presentation at that test can be made before lifting. For \(u<m\) one can use \eqref{calc:267a} or the same \eqref{calc:262a}. The class is embedded under tame lift, by the unscaled polynomial formula. By the tame restriction law of \cite[(4.21.3)]{DeligneHenniart} used in \eqref{calc:287b}, the arithmetic twisting class embeds as well with trace additive character. Intersection with the ground gives the assertion. A twist on the source moves to the other input.

Normalize both determinants to two-power order by such twists, choosing the value at a uniformizer as well as the residue character. The compact value is then two-primary: both totally ramified labels in \eqref{calc:262a} have two-power order by their central restrictions, and the additive term is dyadic. For the arithmetic value let an automorphism of the algebraic numbers fix all two-power roots of unity. The tensor has finite image after normalization and its wild character is fixed. Its conjugate is therefore a tame twist of it by the one-dimensional intertwining space on wild inertia. The determinant is fixed, so the twist has order dividing eight and is unramified. By Galois equivariance of local constants as in the quadratic descent, the quotient of the conjugated root by the original one has two-power order (the square roots of the residue cardinality are fixed). The discrepancy of order dividing \(3n\) thus has no cubic component, by taking an automorphism inverting cubic roots and fixing the dyadic ones.

This proves the last assertion of \eqref{eq:calculation-241}. The first two follow by the cube law since their discrepancies now have two-power order. In the second use the signed variations of Proposition~\ref{calcs:F2.11} over the cubic. This proves the assertions for cyclic descent.
\end{proof}

\begin{lemma}[Intrinsic precision of the recursive coefficients]\label{calcs:F2.13}\label{calc:255vp}
We use the normalized upper presentations of
Proposition~\ref{calc:255ta}, with \(m>1\), \(m\le u<2m\),
\(R=u/2\), \(\delta=2m-u\), and \(j=(u+1)/2\).
At a fixed full ordinary mark, the
normalized coefficients of \eqref{calc:254a}
are intrinsic modulo
\begin{equation}\label{eq:calculation-242}
\fitmath{.86\linewidth}{v_E\Delta{\sf A}>\delta+R/2,\qquad
           v_E\Delta{\sf B}>\delta/2+R/2 .}
\end{equation}
\end{lemma}
\begin{proof}
Write \(\delta=2\nu+1\) and \(d=\lceil j/2\rceil\).
Use steps~(4)--(5) of the proof of Proposition~\ref{calc:255ta}
on two presentations of the same compact class. At \(f\) the
common signed variations give \(v_E\Delta{\sf A}\ge\delta+d\).
At \(f+\varpi h\), with \(v_Eh(z)=\nu+1\), they give the
same bound on \(\Delta{\sf A}-h\Delta{\sf B}\) at the new root.
Affine transport preserves valuation, so
\(v_E\Delta{\sf B}\ge\nu+d\). Since \(R/2=j/2-1/4\),
these bounds suffice for odd \(j\). For even \(j\) equality
in the second bound would leave the single last-column arrow
of grade \(-u+2(d-1/2)=-j\). Step~(5) detects it by the
centre if \(4\mid j\) and by the scalar standards of height
\((2m-j)/4\) otherwise. These data agree, so
\(v_E\Delta{\sf B}\ge\nu+d+1\) in this parity.
\end{proof}

\begin{lemma}[Injectivity of the marked unramified lift]
\label{lem:marked-unramified-injectivity}
In the ranges and normalized presentations of Lemma~\ref{calc:255vs},
the unramified quadratic lift is injective at fixed centre and
fixed individual signed value at the minimizing mark.
\end{lemma}
\begin{proof}
In the upper range, equal lifts give
\(t_A=v_E\Delta A-\delta>u/4\) and
\(t_B=v_E\Delta B-\delta/2>u/4\) by the compact column and
last-arrow argument of Proposition~\ref{calc:255ta}.
Explicitly its polynomial bounds are
\(v_E\Delta A\ge\delta+d\),
\(v_E\Delta B\ge(\delta-1)/2+d\),
where \(j=(u+1)/2\), \(d=\lceil j/2\rceil\);
when \(j\) is even the last arrow removes the sole lower
\(B\)-digit. Unramifiedness descends these bounds to the ground
coefficients. Their last-column grades
\(-u+2t_A,-u+2t_B\) are at least \(1-j\), as in
Lemma~\ref{calc:255vc}. Thus
\eqref{eq:calculation-85} identifies the recursive laws,
and the common-character existence argument of Proposition~\ref{calcs:F5.1} realizes
both ground classes at one coefficient.

By Lemma~\ref{calcs:F2.16} compute the lifts in this presentation.
The moving tests of Proposition~\ref{calc:255l} identify their full
normed field labels. At \(u=m\) we use the generation argument
at the end of the proof of Proposition~\ref{calc:255ta}. The ground-field quotient kills
all units by surjectivity of the unramified norm, and its
uniformizer value has square one. But
\(g_\gamma(\beta)=\varpi^{-m}y\) has valuation
\(-4m+\delta=-2m-u\), which is odd. The equal signed values
in \eqref{calc:262a} exclude that remaining sign.

In the lower range use \eqref{calc:269b} and the
unramified presentation comparison at the end of
Proposition~\ref{calc:255ut}. The relative parameters remain
irreducible on restriction by odd Swan. Equal restrictions
therefore differ at most by the unramified quadratic twist.
That twist preserves the centre and changes the relative
standard root by minus one, so the signed marked formula
excludes it.
\end{proof}

\subsection{Independence of the projective construction}

\begin{proposition}[Comparison over a nonnormal cubic]\label{calcs:F2.14}\label{calc:255vq}
Assume \(m>4e_F\) and \(2m/3<u<2m\). Let \(T\) be a primitive minimizing mark, let \(J/F\) be its nonnormal imprimitivizing tame cubic, and let \(C=JF_2\) be the normal closure, with \(F_2/F\) unramified quadratic. Fix the ground ordinary presentation of \(T\), and let \(P/J\) be a projective inducing field of \(T_J\). For a given arithmetic input over \(F\), its compact inverse over \(J\) at \(P\) and its companion has the prescribed absolute marked value, signed minimizing variations below the projective break, and minimizing powers of Proposition~\ref{calc:255vn}. For an arithmetic class \(W\) over \(J\) with the prescribed odd restriction at \(P\), the compact inverses of \(W\) and \(W\kappa_{P/J}\) lift to the two distinct extensions over \(C\) of their common restriction to \(PC\). At this stage the two choices are distinguished by their
images over \(C\). We do not yet identify the choice preserving
the companion sign over \(J\).
\end{proposition}
\begin{proof}
For the nonnormal cubic we first compare the two possible inverses
over the cubic field. We retain both the powers and the signed variations
for descent to \(F\).

Write \(m_0,u_0\) for the ground indices. Let \(J/F\) be the nonnormal cubic of the primitive \(T\) and \(C=JF_2\) its normal closure. It is totally ramified at the cubic step, with \(3\nmid m_0\) by \eqref{calc:129a}. We use scaled heights \(m=3m_0,\ u=3u_0,\ i=L=m_0,\ R=u/2,\ D=i+b\) over \(J,C\), with \(i<2e_J\). Write \(\sigma,\tau\) for the order-three generator over \(F_2\) and the involution over \(J\). Let \(P/J\) be the projective inducing field at \(T_J\), and use \(PC/C\) as first field at the triple. We keep the actual mark in the ordinary presentation lifted from \(F\), with trace additive character. The label of \(T_C\) there is invariant by the quadratic calculation of Proposition~\ref{calc:255vl}.

\proofstep{1}{Two compact inverses over \(J\)}\hypertarget{proofstep:6612006}{}  Given \(Y\) over \(F\), begin with the compact inverse over \(J\) of \(Y_J\) at \(P\) and its companion. This has the desired comparison over \(J\) at the mark, on all variations at distance \(<i\) in the minimum and on all minimizing powers \(n\) of Proposition~\ref{calc:255vn}. Indeed Proposition~\ref{calcs:F2.11} gives the variations, and for the squares if \(2b<i\) its weak-field argument works over \(J\) too: the count of Proposition~\ref{calc:255vk} uses just the first field and its weak changes. Otherwise use Proposition~\ref{calcs:F2.8}.

We need the following rule also for shifted odd types later in the proof. Given an arithmetic class \(W\) over \(J\) with the prescribed odd restriction at \(P\), take the two compact inverses of \(W,W\kappa_{P/J}\) at the pair. After unramified lift to \(C\), their first-pair outputs are both extensions over \(C\) of the common restriction to \(PC\). In fact Proposition~\ref{calc:255ur}, Proposition~\ref{calc:255vb} give the restriction. Fixed-pair bijectivity makes the two compact inverses distinct.
Their centres agree because \(\kappa_{P/J}^4=1\), and
their signed values at \(T_J\) agree because
\(T_J\kappa_{P/J}=T_J\). Thus
Lemma~\ref{lem:marked-unramified-injectivity} makes their lifts
distinct. The lifted fixed-pair map is injective and the
restriction to \(PC\) is irreducible, so the two outputs exhaust
the two extensions over \(C\). For \(W=Y_J\) precisely one gives
\(Y_C\).

We check separately why either compact inverse can be used for
the stated powers and variations against \(W\). On all inductions
from \(P\) their signed profiles coincide. On the companion
\(P'\) the twisting character becomes unramified quadratic, so
the squares coincide. These assertions hold also in the common
odd towers of Lemma~\ref{calc:255ve}, which preserve both fields.
Use the same full mark \(T_J\) on the two compact inverses.

If \(R/2<i\), the first-field probes give a common coefficient
and the cutoff above \(4b\) by Step~1 of
Lemma~\ref{calcs:F2.10}. That step uses neither a second
projective inducing field nor an absolute endpoint comparison.
It gives all signed variations of distance \(<i\). For the
square of the label quotient the first-field probes give
triviality on the normalized arguments and the companion
probes supply the remaining endpoint. The two- and four-centre
separation of Proposition~\ref{calcs:F1.20} below \(m\), or
Proposition~\ref{calc:255vd} at and above \(m\), applied to
this square gives triviality on principal units. The centre
and the odd valuation in the absolute marked value give
triviality on the full field. Hence the compact profiles have
the same minimizing squares.

If \(R/2>i\), use the zero and close probes of
Lemma~\ref{calc:255vc} at \(P\) alone. They give
\eqref{eq:calculation-236} with \(L=i\), allowing equality.
Steps~1--2 of Proposition~\ref{calcs:F2.7} now give the
minimizing fourth powers. Indeed the first-field fourth powers
are equal on the required probes and \(4b>2i\), so no endpoint
probe is needed there. For a change of distance \(p<i\), keep
the test polynomial fixed since \(p<R/2\). The testing label
changes at height at most \(p\), and the ratio of the two
quartic evaluations belongs to \(U_{E_Q}^{i}\) by the
coefficient bounds. Thus the signed variations agree also in
this case. Equality \(R/2=i\) is impossible since \(u\) is odd.
This proves the comparisons for either choice, leaving the
absolute companion comparison open at this step.
\end{proof}

\begin{proposition}[Equality of the projective fixed-pair maps]\label{calcs:F2.15}\label{calc:255vr}
In Proposition~\ref{calc:255vm} the fixed-pair constructions for the three inducing fields of \(T\) give the identical arithmetic answer, and the three inverse maps agree. This holds on both sides of \(2b=i\). The decisive additional tests are \(T\mu\) with \(\mu\) a ground character. They are common to all three fields.
\end{proposition}
\begin{proof}
Fix the compact input and compare the outputs at \(P_1,P_2\).
Proposition~\ref{calcs:F2.9} supplies the exact roots through
height \(i\) and the signed variations below \(i\) at all
first-field centres of height \(<D\), also in the cofinal towers.
Thus Lemma~\ref{calcs:F2.10} applies with \(P=P_1\), giving
a common odd monic whose label quotient \(\zeta\) kills
\begin{equation*}
\fitmath{.987\linewidth}{P^\times\langle G\rangle U_K^{4b},
                      \qquad K=P[G].}
\end{equation*}
By Lemma~\ref{calc:255ve} these are the comparisons also after cofinal odd scaling. In particular in every such scaling, if \(\mu_P\) has height \(<D\), the ratio at \(T\mu\) gives
\begin{equation}\label{eq:calculation-243}
\fitmath{.86\linewidth}{\zeta(1-z_\mu/G)=1 ,}
\end{equation}
using the norm lift for the scaled character. Here \(z_\mu\) is the ordinary coefficient of \(\mu_P\) on grades \(>D/2\) at \(\psi_P^\circ\). Indeed only the two odd field actions survive in the quotient of \eqref{eq:calculation-178}. The induced tests are actual common inductions, irrespective of whether the scalar change itself is small on the ground.

If the last principal grade \(t\) of \(\zeta\) exists, then \(0<t<4b\). We use scaled letters with \(t\) multiplied by the ramification degree, which is its actual last grade by norm and trace. Put
\begin{equation*}
\fitmath{.987\linewidth}{N=4D,\qquad M=N+4i,\qquad
       c\in\{1,3,5,7\},\quad c\equiv M\pmod 8 .}
\end{equation*}
Choose \(l\in\{0,\ldots,7\}\) such that \(t'=t-lc\equiv c\bmod8\). This is possible because \(c\) is odd. We use scalar centres of height \(h_0=(M-c)/8\) and perturbations of height \(h=(M-t')/8\). Both exceed \(i\) by increasing margins, since \(4b-t\) scales, and both are below \(D\) by increasing margins. Their restricted heights are \(2h_0-i,2h-i<D\). In particular \eqref{eq:calculation-243} applies also to every product of a centre and a perturbation.

Here is the precision of those scalar directions. For a ground coefficient \(C\) of height \(h\) the normalized restriction coefficient can be taken as
\(z_\mu=(C+a_C)/s,\qquad v_P a_C\ge-i-h .\)
On \(v_Px>D/2\) the norm increment \(\Tr x+Nx\) has ground order \(>h/2\), by the trace ideal and \(D>h\). The norm phase is additive by the same trace bound on cross products, and trivial for \(v_Px>h\), giving the displayed adjoint by duality. This proves the formula, including for \(h_0\). Thus \(a_C/C\) has order at least \(h-i\) in \(P\), tending to infinity. We may take the exact ground midpoints \(C=a\pi^{-h}\) with arbitrary residue lifts \(a\); they are achieved by extending the ordinary law. The coefficient of a product on this subgroup is the sum. Consequently the centre terms \(z_\mu/G\) and perturbation terms there can be taken, to any fixed additional number of grades, as
\begin{equation*}
\fitmath{.987\linewidth}{c_j X,\quad a_j V,\qquad
             X=\pi^{-h_0}/(sG),\quad V=\pi^{-h}/(sG),
             \qquad v_KX=c,\quad v_KV=t' .}
\end{equation*}
Take \(l+1\) distinct nonzero residue centres after unramified enlargement. Dividing \eqref{eq:calculation-243} at a product by \eqref{eq:calculation-243} at its centre shows that \(\zeta\) kills
\begin{equation*}
\fitmath{.987\linewidth}{1-\frac{a_j V}{1-c_j X}
                        \quad\bmod U_K^{t+1}.}
\end{equation*}
A zero perturbation is allowed. Prescribe the moments \(\sum_j a_j c_j^r\) in the residue field to be zero for \(0\le r<l\) and arbitrary for \(r=l\), by the Vandermonde matrix. In the product the vanishing moments disappear through grade \(t\): sums of these Teichm\"uller products with zero residue gain at least \(v_K2\), which tends to infinity. Terms with two numerators also disappear since \(2t'>t\). The surviving increment is an arbitrary grade-\(t\) digit times the direction \(VX^l\) of that grade. This contradicts the last grade. In particular the argument needs no prescribed residue for the tame degree. To check the precision uniformly, \(D=i+b\) gives \(h-i=(4b-t')/8,\ D-h_0=(4b+c)/8\), and \(t-t'\le49\). These margins tend to infinity, while only the first \(49\) extra grades can enter the moment comparison. The trace ideal of a quadratic of break \(i\) sends a grade \(v>D/2\) to order at least \(\lfloor(v+i+1)/2\rfloor>h_0/2\). The cross term in the norm at two such increments is a trace of grade \(>D\), hence of ground order \(>(D+i)/2\ge h_0\). These bounds justify the use of products of independent scalar directions above.

The ground restriction and the value at \(G\) now give
\(\zeta=1\), hence equality over \(P_1\). Interchanging the
two fields gives equality over \(P_2\) as well. By
\eqref{calc:253c} the restrictions to each of the three
fields are irreducible. Thus if the two outputs differed
they would differ both by \(\kappa_1\) and by \(\kappa_2\),
giving a self-twist by \(\kappa_1\kappa_2=\kappa_3\)
contrary to irreducibility over \(P_3\). This proves equality
of the maps and of their inverses by the fixed-pair bijections. The proof uses the strict endpoint cutoff from the signed ball; the adjoint need not be negligible at \(h=i\).
\end{proof}

\begin{lemma}[Independence of the marked upper lift]\label{calcs:F2.16}\label{calc:255vs}
Fix the ordinary mark, including its label, in Proposition~\ref{calc:255ta}. For the normalized upper classes with \(m>1,\ m\le u<2m\), the following lifts are independent of the remaining normalized presentation:

\noindent\(\bullet\)\enspace unramified quadratic, with unsigned norm on the quartic and the genuine lifted mark;

\noindent\(\bullet\)\enspace cyclic tame cubic, with both norm labels;

\noindent\(\bullet\)\enspace nonnormal tame cubic, with unsigned norm on the quartic and the true signed mark.

The assertion for the lower relative input uses just \eqref{calc:269b} at the fixed ordinary mark and actual restriction.
\end{lemma}
\begin{proof}
\proofstep{1}{Unramified independence of presentation}\hypertarget{proofstep:6620323}{}
At a fixed full mark use the norm comparison in the proof of
Lemma~\ref{lem:marked-presentation-descent}. The precision
required there is exactly the last-column bound of
Lemma~\ref{calcs:F2.13}. We check the prescriptions over the
unramified quadratic. The true quadratic label is the norm
pullback on principal units with the unramified minus sign
on a uniformizer by Proposition~\ref{prop:tamelabel}.
For the quartic use the unsigned
norm. The first norm expansion of Proposition~\ref{calcs:F5.2}
gives \eqref{calc:255a} also in degree two. Indeed the norm
increment has grade at least \(j=(u+1)/2\), and
\(2j=u+1\), \(2j+\delta=2m+1\) kill the products in
the derived and error traces respectively. Thus the two
recursive laws and the full norm labels give the same
lifted class by the matrix comparison. At the mark
\(v_E(f_\beta(\gamma))=\delta-4m\) is odd, so
\eqref{calc:262a} gives minus the square of its ground value.

\proofstep{2}{Presentation independence over cyclic cubics}\hypertarget{proofstep:6623014}{}
For a cyclic cubic this is
Lemma~\ref{lem:marked-presentation-descent}(1). The centre is
prescribed, including when three divides the residue group order.

\proofstep{3}{Presentation independence over nonnormal cubics}\hypertarget{proofstep:6623272}{}
For a nonnormal cubic the true mark again has the norm label
on principal units by Proposition~\ref{prop:tamelabel}.
The permutation sign is unramified. The normal closure is
unramified over the cubic, so the product expansion proving
the recursion has error grade at least \(2j_K+3\delta=6m+1\)
and \(2j_K=3u+1\). The same matrix comparison now gives
independence over the cubic itself. If two such lifts agree,
their last-column bound descends and both ground classes
can be read at one coefficient. The norm is onto on principal
units since it contains every cube. The centre fixes residue
units, and the norm on valuations has factor one. Thus the
lift is also injective at fixed centre.
\end{proof}

\subsection{Change of presentation at a fixed mark}

\begin{proposition}[The two-sided map at a primitive mark]\label{calcs:F2.17}\label{calc:255vt}
For \(m>4e_F,\ 2m/3<u<2m\) with primitive mark \(T\) the following rule is a bijection at that mark, with the prescribed centre. It gives \eqref{eq:calculation-241} and, for every ground
line \(\mu\),
\begin{equation}\label{eq:calculation-244}
\fitmath{.86\linewidth}{J_Y(T\mu)=J_\Pi(T\mu).}
\end{equation}
The rule uses the canonical triple map of
Proposition~\ref{calc:255vr}. We hold fixed an ordinary presentation of the ground mark.
\end{proposition}
\begin{proof}
\proofstep{1}{Cyclic descent of the projective map}\hypertarget{proofstep:6624948}{} Suppose first that the splitting cubic is cyclic.  At the splitting cubic the unique common projective map and its inverse commute with Galois, by Proposition~\ref{calcs:F2.15} and transport of the fixed pairs. Lift either input and apply this map. Descend the other by Proposition~\ref{calcs:F2.12}. The two operations are mutually inverse: on the arithmetic side impose the determinant; on the upper compact side use
uniqueness at the prescribed mark and centre in the cyclic
bijection of Lemma~\ref{lem:marked-presentation-descent}(1), and in the
lower relative case use \eqref{calc:269b} with
Lemma~\ref{calc:255vs}. In the relative case the fourth-power correction on the cubic quotient is as in Proposition~\ref{calcs:F2.12}. Each field at the triple gives all individual induced tests.

\proofstep{2}{Nonnormal descent of the projective inverse}\hypertarget{proofstep:6625665}{} Suppose now that the splitting cubic is nonnormal.  We use \(J,C,P\) as in
Proposition~\ref{calc:255vq}. We descend the unique inverse selected
by Proposition~\ref{calc:255vr} at the triple.

The lift from \(J\) to \(C\) is injective at fixed centre and
fixed signed value at \(T_J\) by
Lemma~\ref{lem:marked-unramified-injectivity}.

For an arithmetic input \(Y\) take the two fixed-pair inverses over \(J\) of \(Y_J\) and \(Y_J\kappa_{P/J}\). They have the same determinant and marked value since the mark is induced from \(P\). They are distinct since the restriction to \(W_P\) is irreducible. Their lifts to \(C\) are distinct by the preceding paragraph. The map Proposition~\ref{calcs:F2.15} on those lifts gives two extensions of the same irreducible restriction to \(W_{PC}\), by Proposition~\ref{calc:255ur}, Proposition~\ref{calc:255vb}. Consequently they exhaust the two extensions, and exactly one gives \(Y_C\). This last equality uses both injectivity of the triple map and the quadratic index. It cannot be inferred from the product of the two signs.

The chosen lifted compact class over \(C\) is invariant under
the entire Galois group by equivariance and uniqueness in Proposition~\ref{calcs:F2.15}.
For \(u\ge m\), apply
Lemma~\ref{lem:marked-presentation-descent}(2). Its presentation
independence hypothesis is Lemma~\ref{calc:255vs};
the full mark and centre are the ones fixed above.

For \(u<m\) use the relative Weil parameter over the ordinary
quadratic field \(E\) of the mark. Since \(E/F\) is ramified
and the only quadratic in \(C\) is unramified,
\(\Gal(EC/E)\simeq S_3\). Write \(R_J\) for the parameter over
\(EJ\) of the selected inverse. Its restriction \(R_C\) to
\(EC\) is irreducible by odd Swan and is invariant under this
\(S_3\) by equivariance of \eqref{calc:269b} at the fixed
presentation. Indeed the mark is the true restriction and the
normalizer \(z/f'(z)\) is unchanged by a ground rescaling of
\(z\). The cyclic extension argument in the next paragraph,
applied over \(E\), extends \(R_C\) uniquely with prescribed
restriction \(R_J\). The descended parameter has Swan \(u\)
by tame scaling. It gives the desired compact class by
\eqref{calc:269b}, with the prescribed centre by \eqref{calc:258a}.
In fact a discrepancy of centres would restrict trivially to
\(W_J\), hence factor through \(S_3\) and be trivial on a
transposition. Such a character is trivial. Using actual
restriction of the relative parameter retains the valuation
sign of the quadratic lift.

Conversely lift a compact input to \(J,C\). By Proposition~\ref{calcs:F2.15} its image \(Y_C\) is invariant. Exactly one of the fixed-pair answer over \(J\) and its twist by \(\kappa_{P/J}\) restricts to \(Y_C\), by the same irreducible restriction to \(W_{PC}\). For completeness the extension to \(W_F\) with this prescribed \(W_J\)-action is unique. First extend \(Y_C\) across the normal cyclic group of order three in \(S_3\), using a rescaled generator intertwiner. The three choices form a torsor on which the remaining involution acts by inversion on differences. It fixes a unique choice, which extends across the last cyclic quotient of order two. The two extensions differ by the sign of \(S_3\), detected on \(W_J\) since \(J/F\) is nonnormal. Exactly one restricts as prescribed. Its determinant is correct since a character of \(S_3\) trivial on a transposition is trivial. The two constructions now invert one another by uniqueness.

For the powers and signed variations in \eqref{eq:calculation-241}, either choice
over \(J\) has the required comparisons by Proposition~\ref{calc:255vq}.
Finally use \eqref{eq:calculation-238}. The two cubic signs are identical. The proof removing the cubic component in Proposition~\ref{calcs:F2.12} uses just the minimizing powers over the cubic, the true lifted mark, tame twisting and the pure odd tensor, all available here. The signed variation therefore descends by coprimality. At the ground mark the signed value descends as well, and \(3\nmid m_0\) excludes a ground endpoint of distance \(m_0/3\).

\proofstep{3}{Translates of the mark}\hypertarget{proofstep:6629386}{}  Over the cubic every \(T_J\mu'\), even with arbitrary \(\mu'\) over the cubic, is induced from the first projective field. The possible twist at the nonnormal step is trivial on that field. This gives the entire signed assertion over the cubic. At a minimizing translate use Proposition~\ref{calc:255vl} and the ground \(n\)-th powers to get \eqref{eq:calculation-244}.

For the other translates write \(s=(2m+u)/8\). The tensor \(YT^\vee\) is wild-irreducible of slope \(s\) by Proposition~\ref{calcs:F2.12}, and \(s>m/3\). Thus a nonminimizing translate has height \(h=\Sw\mu>s\). The twisted tensor is still wild-irreducible; its Swan is \(8h\). Also \(T(T\mu)^\vee\) has slope \(h\), since the projective break is \(m/3\). Their arithmetic cubic powers have no extra sign, by the permutation calculation of Proposition~\ref{calcs:F2.8} at even Swan.

On the compact side divide by the square of the quadratic reference at this test. For \(m\le u<2m\) use the individual resultant \eqref{eq:calculation-211}. All arguments embed by the power calculation of Proposition~\ref{calc:255tb}, which works also with the cubic normal closure for the norm expansion. In particular on changing a scalar coefficient the genuine quadratic label is multiplied by the determinant character, and in the distinct-polynomial case the lifted representative satisfies the same intersection prescription. The true extra cubic sign in a testing field label is absent on \(f_\beta(\gamma_Q)/g(\gamma_Q)^2\), a principal unit, and the mark label occurs squared. For \(u<m\) use \eqref{eq:calculation-181} or its unequal-depth version. The relative quadratic evaluates its field action on a principal unit and its central action on \(B\); the extra quadratic sign is trivial on central elements of even field valuation. The \(\alpha\)-argument is principal and the same intersection calculation of Proposition~\ref{calcs:F1.15} applies. Hence \eqref{eq:calculation-244} holds cubed in both cases.

Its discrepancy is invariant under tame changes of \(\mu\). Indeed in these relative formulas the testing label changes trivially on the principal argument; at unequal depth for \(u<m\) the endpoint is unchanged. For the relative arithmetic value the tame twisting classes coincide over the cubic by comparison at all the cubic tame changes. They embed from the ground by \cite[(4.21.3)]{DeligneHenniart} as in Proposition~\ref{calcs:F2.12}, proving the assertion. Unramified changes follow by conductors. We can normalize \(\det Y,\det T,\mu\) to two-power order: change the source by a tame character and change the test independently, moving either change to \(\mu\); the choice of mark in the formula can also be twisted with its test, retaining the same scalar-translate family. Equivalently twist \(T\) and \(Y\) simultaneously first to normalize \(T\), then twist the source alone, and finally normalize \(\mu\). These operations preserve comparison over the cubic by the same move to the scalar test change. They preserve the indicated compact lifts: at a tame twist the coefficient and the principal laws stay fixed, with just the determinant action on the label.

Now the compact relative expression is two-primary by the central restrictions on the totally ramified labels, using \eqref{calc:258a} for the relative quadratic. The quadratic reference itself is fixed by every automorphism fixing the dyadic roots of unity: the character of \(\End T\) is rational, since its three nontrivial lines over the projective tame splitting field are permuted with quadratic action on the stabilizers. More explicitly their sum is induced from the quadratic self-twist on that cubic, by the conjugation action on the one-dimensional intertwining lines. The remaining scalar has two-power order. Thus local-constant equivariance gives the assertion. We apply the wild intertwining-line argument of Proposition~\ref{calcs:F2.12} to \(YT^\vee\mu^{-1}\) to remove the cubic component. This proves \eqref{eq:calculation-244}.

This is a marked bijection. It does not identify maps from different projective groups, or claim all individual minimizing signs from \eqref{eq:calculation-244}.
\end{proof}

\begin{proposition}[Transport by a second projective line]\label{calcs:F2.18}\label{calc:255vu}
At a split projective triple as in Proposition~\ref{calc:255vr} let the three quadratic self-twists be \(\kappa_1,\kappa_2,\kappa_3\), all of break \(i=m/3\). The same arithmetic answer gives every individual induction, at any conductor, from every field with character
\begin{equation*}
\fitmath{.987\linewidth}{\kappa_a\xi,\qquad \xi^2=1,\quad
                   \Sw\xi\le b,\qquad
                       b=(u-2i)/4 .}
\end{equation*}
The inverse is identical at all these pairs. More generally take the orbit obtained by the following operation on minimizing triples: hold one line fixed and multiply the other two by the same quadratic character of height \(\le b\). All the triples so obtained have the same fixed-pair correspondence.
\end{proposition}
\begin{proof}
Indeed to change the second line use the first field \(P\) and write \(T=\Ind_{P/F}\chi\), with involution \(s\). Thus \(\chi/\chi^s=(\kappa_2)_P\), with subscript denoting norm pullback. Put \(j=\Sw\xi\), taking zero at the unramified character. There exists a line \(\beta\) on \(P\) of height \(\le i+j\) such that
\(\beta/\beta^s=\xi_P .\)
Prescribe \(\beta(x/sx)=\xi_P(x)\); this is well-defined since the restriction to ground elements is trivial. When \(x/sx\in U_P^{i+j+1}\), write \(x=a+d\pi_P\). The uniformizer difference has order \(i+1\). The term \(d\pi_P\) cannot dominate, and dividing by \(a\) puts \(x/a\) in \(U_P^{j+1}\). The prescribed value is one since \(j<i\), by quadratic restriction. The character therefore extends modulo the prescribed unit group, as claimed.

Since \(i+j<D=i+b\) (the endpoint for \(b\) is nonintegral), \(\Ind(\chi\beta)\) is minimizing. Its two other self-twists are precisely \(\kappa_2\xi,\kappa_3\xi\), still of break \(i\). They give actual inducing fields by the two eigenspaces of the self-intertwiner. We apply the fixed-pair independence within \(P\) and Proposition~\ref{calcs:F2.15} at the new triple. This proves the individual assertion and permits iteration. It is important here that the shared field is held fixed while the other two are changed; the two weakly separated quadratic characters by themselves cannot both induce this test.
\end{proof}

\begin{proposition}[Independence of ordinary data in primitive descent]\label{calcs:F2.19}\label{calc:255vv}
In the nonsplit ranges with \(m>4e_F\), the compact lifts of Lemma~\ref{calc:255vs} are independent of the ordinary presentation of the mark and of replacing it by another minimizing test with the same \(u\). This holds for the cyclic cubic, nonnormal cubic, and unramified quadratic lifts described there. Consequently the primitive correspondence of Proposition~\ref{calc:255vt} at a fixed test is independent of its ordinary presentation.
\end{proposition}
\begin{proof}
\proofstep{1}{Cubic signs and ordinary changes}\hypertarget{proofstep:6636569}{}  In Proposition~\ref{calc:255vl} one may use the true tame lift proved for rank two. At a nonnormal cubic the determinant of the permutation is the unramified quadratic (inertia acts by a three-cycle). The odd Swan gives one minus in the odd quadratic standard and in the rank-eight marked tensor. The induction constants raised to the indicated powers are trivial by duality at \(-1\). The same test sign occurs on the compact side because the endpoint has odd valuation. For the cyclic comparison use steps~(1) and~(2) of
Lemma~\ref{calcs:F4.12} over each inducing field. As in
step~(2) of Proposition~\ref{calcs:F2.8}, the two shifted
odd quartics have the same determinant, and the induced tests
give equal cubes of their standards at every twist of height
\(<D\), also in the compatible towers.
In the nonnormal case the two restrictions over the unramified quadratic differ on descending at most by its unramified sign; checking the absolute odd standard on each of the two inducing fields removes it separately.

For a fixed ordinary mark, Lemma~\ref{calc:255vs} compares
the two full labels by the ordered product of the conjugate
matrices. Below we also change the ordinary mark. For the
change of its label the error already has grade \(r(m+1)\),
so every product of two errors has grade greater than \(2rm\).

Finally the operation of Proposition~\ref{calc:255vu} is converse to the change of inducing field before Proposition~\ref{calc:255vm}. For \(j\le b<i\), \(x/sx\in U_P^{i+j+1}\) forces \(x\) to have even valuation and after scalar division to be in \(U_P^{j+1}\); this follows directly by comparing the two terms of \(a+d\pi_P\). Hence the prescribed character really extends at height \(i+j<D\). This verifies the step with one field fixed and both other quadratic characters multiplied by the same character.

\proofstep{2}{Normalization compatibility for \(m\le u<2m\)}\hypertarget{proofstep:6639962}{} Assume that \(m\le u<2m\).  We detail why the two normalization changes of Proposition~\ref{calc:255tb} commute also with an unramified extension of degree two. For the polynomial change \(f\mapsto f_h\) of \eqref{eq:calculation-313} the normalized law commutes by the product expansion in Proposition~\ref{calc:255vb}, with the displacement gain \(\nu+1\) in products of at least two increments and \(2d+\nu+1>m\). Valuation signs do not enter that law. In a tame cubic the same proof uses the scaled grades as in Proposition~\ref{calcs:F2.8}. Thus one can keep the full quartic label while changing the normalized polynomial.

For a change of the label at the same polynomial use the matrix adjustment of Lemma~\ref{calcs:F5.3}. Its linear functional extends by trace, since all terms beyond the linear one in the norm of the increment reach the ordinary grade \(a\), by \(2d_K>r(a-1)\), with \(r\) the ramification index and \(d_K\) the scaled cutoff. The two old and new weight lines match by the calculation there. We check the norm identity of the resulting full quartic labels without using an odd power. Write \(x'=(1+R)x\) at an arbitrary element of the new field over the lift, with \(x\) in the old one and \(R\) of grade at least \(r(m+1)\). This uses the multiplicative congruence of fields in Lemma~\ref{calcs:F5.3}. The ratio of their two norms is \(1+R_0\). Compute it as a product over the embeddings in a normal closure, using the same order for both products. Modulo grade \(2rm+1\), \(R_0\) is the sum of the conjugate \(R\)'s conjugated as matrices by partial products of conjugates of \(x\). Indeed all chain translations preserve the filtration under conjugation and every product with two errors is deeper. The partial products commute with \(\beta\). Consequently
\begin{equation*}
\fitmath{.987\linewidth}{\psi_F(\tr\beta R_0)
             =\psi_K(\tr\beta R).}
\end{equation*}
The left side uses the ground ratio of norms, of grade at least \(m+1\). By \eqref{calc:257a} these are precisely the corrections from \(x\) to \(x'\) for the normed and transported labels respectively, including on odd valuations. This proves the norm compatibility even for the even degree step.

Any maximizing ordinary polynomial may be reached in the first change by Lemma~\ref{calc:255q} and Proposition~\ref{calcs:F5.1}, and any desired label in the second. Thus Lemma~\ref{calcs:F2.16} at the same polynomial and label gives the independence. The argument works with the same scaled estimates in the cofinal Galois towers as well.

\emph{Comparison of two classes.}
Suppose two classes with the same centre are presented together
at one coefficient and recursive character. Put \(j_D=(u+1)/2\)
and write \(\zeta\) for the quotient of their full field labels,
trivial on \(F^\times U_D^{j_D}\). To move the pair to another
common minimizing test, first use \eqref{eq:calculation-313}
with the same transported label for both. This keeps the quartic
field and both full labels. For the prescribed change of that
test label use the same matrix adjustment for both classes.
The correction at \(x'=(1+R)x\) in \eqref{calc:257a} is the
same for both, so the new quotient at \(x'\) is \(\zeta(x)\)
for odd valuations. The assertion for even valuations follows
by taking quotients of two such elements.
The congruence of the two multiplicative sets modulo
\(1+\frP^{m+1}\) in step~(1) of
Proposition~\ref{calcs:F5.1} respects every principal grade
through \(j_D\le m\), in both directions.

At the new full mark there can still be two choices of common
quartic coefficient. Write \(b,y,D,\zeta\) and
\(b',y',D',\zeta'\) for the two presentations of the same
ordered pair. Put \(\nu=(\delta-1)/2\). For each affine \(h\)
of \(v_E h(z)\ge\nu+1\), use \(f+\varpi h\) and the same
test label in both by \eqref{eq:calculation-313}. The signed
quotient at the mark and the quotient relative to the mark
in \eqref{eq:calculation-97} give
\[
 \begin{aligned}
 \zeta(\varpi^{-m}y)&=\zeta'(\varpi^{-m}y'),\\
 \zeta(1+h(b)/y)&=\zeta'(1+h(b')/y').
 \end{aligned}
\]
These identities preserve the last principal grade of the
quotient and of every power of it. Indeed \(x=h(b)/y\) and
its counterpart have grade \(2v_E h(z)-\delta\), and such
increments supply every digit at each positive odd grade.
At even grade \(l\) use
\((1+x_1)(1+x_2)/(1+x_1+x_2)\), taking a fixed nonzero
grade-one digit and a variable digit at grade \(l-1\).
The leading increment is \(x_1x_2\) on both sides. The
three factors are allowed since the affine space is additive.
Starting at \(U^{j_D}\) and descending one grade at a time,
triviality on \(U^l\) therefore transfers in either direction.
The first identity also detects triviality on valuations
once the units agree, since \(\varpi^{-m}y\) has odd grade
\(-(2m+u)\) and ground valuations are multiples of four.
This comparison uses only the common test values of each
fixed class in its two presentations.

\proofstep{3}{Mark compatibility for \(u<m\)}\hypertarget{proofstep:6642544}{} Assume that \(u<m\).  We use \eqref{calc:269b}. At a change of minimizing label in the same ordinary group the relative parameter changes by its inverse twist; this commutes with restriction. The unramified quadratic assertion across ordinary presentations is the length-\(a\) transfer at the end of Proposition~\ref{calc:255ut}. For the cyclic cubic we give the cube check explicitly, since equality of cubes of arbitrary tame responses would be insufficient.

Both lifted classes are invariant, so at the first ordinary presentation they descend by \eqref{calc:269b} and the relative argument of Proposition~\ref{calc:255vo}, with the prescribed centre. Invariance of the extracted parameter follows by \eqref{calc:258a}, \eqref{calc:263a} and Proposition~\ref{calcs:E2.8}, as in Lemma~\ref{calcs:F5.3}. The two descents over the ground field have identical cubes of the scalar standards and the signed minimizing tests: each presentation in lifting has those powers at every embedded scalar and minimizing test by \eqref{calc:258a}, \eqref{calc:267a} and the true quadratic power rule. For the minimizing tests use that the entire ball is at the same ordinary group since \(u<m\), so its changes lift by norm. The scalar standards use the relative centre on the embedded \(\gamma+C\), including the high scalar shifts.

Take the two descents now at the same ground presentation. Their relative centres agree by \eqref{calc:258a}: the ratio is trivial on ground scalars and has cube one on all \(\gamma+C\), hence everywhere. The quotient by ground scalars has only two-primary finite quotients. The relative quadratic standards at all low changes therefore have the same cubes. Write \(p_a,n_a\) for their traces and norms at height \(R=u/2\). For \(X\) of height \(\lfloor R\rfloor\), vary the low change by a principal character of height one, also doing this at zero. This is available since \(u>2m/3,\ u\) odd and \(m>4e_F\) imply \(R/2>1\). By \eqref{eq:calculation-180}, or the ordinary quadratic formula, the principal variations are two-primary and give
\begin{equation*}
\fitmath{.987\linewidth}{1-p_1 X/n_1+X^2/n_1
            \equiv 1-p_2 X/n_2+X^2/n_2\pmod {U_E^2}}
\end{equation*}
in multiplicative notation. Both ratios are principal and \(X^2/n_a\) has grade one. Vary the residue of \(X\): for residue size greater than two the linear and quadratic coefficients separate, giving \(n_1/n_2\in U_E^1\). For size two this last assertion is automatic.

Thus the actual standard ratios at all these low characters, including every lower height, are two-primary. The low-label argument ratio is principal. For the two field labels on the odd quadratic coefficients \(g_a\), compare their squares using \(g_a^2/(-n_a)\) principal and their common central action on \(-n_a\); all further changes \(1-X/g_a\) are principal. The additive terms are dyadic. Cubing now loses nothing, and Proposition~\ref{calcs:E2.8} identifies the descents and therefore their lifts. This also proves the independence in a cofinal odd Galois tower by the same descent, or directly by the prime-to-order argument of Lemma~\ref{calcs:F5.3}.

In a nonnormal cubic, lift further by the unramified quadratic. The classes there agree by taking the steps in the other order. At one fixed ordinary presentation over the cubic the relative parameters therefore agree over the unramified quadratic and can only differ by its unramified quadratic twist, by irreducibility. Their equal absolute marked roots by Proposition~\ref{calcs:F2.8} exclude this twist by odd relative Swan.

Finally at a primitive mark the common projective correspondence over the normal closure now uses the same lifted class for every presentation. In the nonnormal case the lift to the cubic itself is also the same; independence at the pair there and the unique choice of extension in Proposition~\ref{calcs:F2.17} give the identical ground answer. The cyclic case is immediate by determinant descent.
\end{proof}

\subsection{Variation of a primitive mark}

\begin{proposition}[Individual powers at projective and primitive marks]\label{calcs:F2.20}\label{calc:255vw}
At a split projective triple all scalar and rank-two comparisons have their individual squares, also off the minimum. The same is true at a primitive mark split by a cyclic cubic. For a nonnormal primitive cubic the comparison has its fourth power everywhere and its square at every unramified quadratic induction. These assertions concern the two-sided marked maps of Proposition~\ref{calc:255vr}, Proposition~\ref{calc:255vt} with \(m>4e_F,\ u>2m/3\). The better signed conclusions already obtained are unaffected.
\end{proposition}
\begin{proof}
\proofstep{1}{Three quadratic twists of the discrepancy}\hypertarget{proofstep:6647170}{}  Denote the ground discrepancy at a test \(Q\) by \(D(Q)\), using positive labels of the dual test as in Proposition~\ref{calc:255va}. At a split triple we have simultaneously
\(D(Q\kappa_a)=D(Q)^{-1}\qquad(a=1,2,3)\)
by Proposition~\ref{calcs:F2.15}, Proposition~\ref{calc:255uo}, Proposition~\ref{calcs:F1.26}. This includes scalars by the split inductions and the case of an induction from the indicated field by its individual comparison. Since \(\kappa_1\kappa_2=\kappa_3\), this gives the squares. The same three equations prove invariance of the discrepancy under every one of these twists. Moreover the arithmetic class restricts to the common triple answer of the unramified quadratic compact lift: by Proposition~\ref{calc:255ur}, Proposition~\ref{calc:255vb} equality holds on each enlarged inducing field, and the independent ramified characters have different restrictions. The possible differences lie in the intersection of two different order-two character groups, hence are trivial.

\proofstep{2}{Power laws under cubic and unramified lifts}\hypertarget{proofstep:6648196}{}  For a scalar, or for an irreducible test with wild-irreducible quadratic core, the discrepancy at restriction to a cyclic cubic is the cube of the original. For an unramified quadratic extension it is the square. Here one uses the true arithmetic restrictions and the compact lifts of Proposition~\ref{calc:255vv}. We give the checks for the nonminimizing tests.

All arithmetic tensors have no tame summand, since the quartic is irreducible on wild inertia. For the cyclic cubic use the tame power rule in Proposition~\ref{calc:255vl}; for the unramified quadratic the sign is the parity of the pair Swan. This is even off the minimum, by the conductor formulas (the distinct same-depth contact has twice an integral distance contribution). For the scalar it is even by \(2m\) and \(4h\). At the minimum it is odd, precisely the testing-label sign of Proposition~\ref{calcs:F1.18}, Proposition~\ref{calcs:F1.27} in the unramified step and absent in the cyclic cubic.

In the upper row \eqref{calc:257b} gives the scalar powers directly. For the other tests use the individual expression \eqref{eq:calculation-211}, including the reference square. The argument \(f_\beta(\gamma_Q)/g(\gamma_Q)^2\) is principal by dominance of the quadratic square in the distinct-depth and nonmaximal contact formulas. All expressions embed by the calculation at the end of Proposition~\ref{calc:255tb}; for the even unramified step its intersection and norm computation is unchanged, and the sign of a true lifted quadratic label is trivial on the principal argument or occurs squared. Scalar translations on that core use the determinant, so they obey the same calculation. The rank-two reference square acquires no sign. In the lower row use \eqref{calc:258a}, \eqref{calc:275a} for unequal depths, with the actual rank-two comparisons; the second reference label is multiplied by the relative centre, which lifts by norm. For distinct equal-depth contacts use \eqref{eq:calculation-181}. Its testing argument is principal, the central action lifts by norm, and the relative field label is evaluated on a principal unit. This proves the claimed powers. The same arguments apply at tame changes of these tests, including unramified changes.

\proofstep{3}{Cyclic descent}\hypertarget{proofstep:6650456}{}  The cyclic construction gives \(D(Q)^6=1\). To remove three, first observe that the discrepancy is invariant under tame and unramified changes of the test. Over the cubic, variation on a residue character has odd order, by the arithmetic twisting class and the explicit compact actions, and has square one. On descent the arithmetic class embeds by \cite[(4.21.3)]{DeligneHenniart} as in Proposition~\ref{calc:255vo}. The compact class embeds as well. For the scalar this is the norm argument in \eqref{calc:257b}, with the high scalar root to the fourth power when present, or \eqref{calc:258a}. For quadratic tests outside the minimum the additional action beyond the rank-two references is trivial on a tame change by the principal arguments just exhibited, or the entire answer consists of rank-two factors as in \eqref{calc:275a}. The reference twisting classes embed by the same tame rule. Their wild parts have no invariants in the cases in which they are used: unequal depths, or positive distinct contact outside the optimum. At the minimum use Proposition~\ref{calcs:F2.12}. This gives the asserted invariance by intersection with the ground. Unramified changes use just the conductors.

For these tests the argument following Lemma~\ref{lem:one-tower}
applies. A wild-irreducible quadratic has no nontrivial
unramified self-twist by Schur's lemma, so its compact
correspondent has a totally ramified type. The source is in
the totally ramified stratum. Since \(D(Q)^6=1\) and the
variation just proved is trivial, \(D(Q)\) has two-power
order. Hence \(D(Q)^2=1\).

\proofstep{4}{Unramified induction}\hypertarget{proofstep:6652804}{}  For \(Q=\Ind_{F_2/F}\mu\) the ground discrepancy equals the scalar discrepancy over \(F_2\) at \(\mu\). Arithmetic induction has fourth-power constant one. For the lower compact row this follows directly from \eqref{calc:275a}, \eqref{calc:258a} and quadratic induction; the full depth of the unramified induction is integral. In the upper row use \eqref{eq:calculation-211}: the coefficient polynomial of the test is the product of the two conjugate scalar factors, the upper character on the principal argument is the inducing line, and the quartic label on their product is the unsigned norm lift on one factor. The same assertion for the reference square follows by quadratic induction. This argument includes zero coefficients for tame regular induction, and a split induction follows by the same products.

Over \(F_2\) the lifted arithmetic and compact inputs at a cyclic primitive mark are again matched. Indeed take the two extensions in the other order. The triple comparison commutes with the unramified step by the first paragraph, and the cyclic determinant descent is unique. The compact prescriptions commute by norm transitivity or actual restriction. At a nonnormal primitive mark the same assertion follows directly from the defining agreement over the normal closure in Proposition~\ref{calcs:F2.17}, now cyclic cubic over \(F_2\). Hence both cases give the individual squares at every unramified induction by the scalar result. Finally in the nonnormal case the unramified power rule for all other tests gives their individual fourth powers from the cyclic case. This proves all assertions. No square has been used to specify an individual sign.
\end{proof}

\begin{proposition}[Changing a primitive mark within the close orbit]\label{calcs:F2.21}\label{calc:255vx}
We use a primitive minimizing \(T\) as in Proposition~\ref{calc:255vt}. Let \(C\) be the normal closure of its projective tame cubic, \(r=e(C/F)\), \(i=rm/3\) and \(b=(ru-2i)/4\). Let \(\kappa_1,\kappa_2,\kappa_3\) denote the inducing characters of \(T_C\). Consider all minimizing \(Q\) for which \(Q_C\) has an inducing field of character \(\kappa_a\xi\) with \(\xi^2=1,\ \Sw_C\xi\le b\). The following are consequences for individual signs.

\noindent\(\bullet\)\enspace For a cyclic cubic the ground maps at \(T,Q\) coincide in both directions, with every individual translate \(Q\mu\).

\noindent\(\bullet\)\enspace For a nonnormal cubic the two arithmetic answers at a fixed compact input differ at most by the unramified quadratic. Thus all nonminimizing individual factors, including scalars, are independent of this change of map, and every nonminimizing translate \(Q\mu\) has its correct signed value. For minimizing translates there is at most one common sign on the entire translate family.

The condition includes the full ball
\(S(T,Q)-m < (i+b)/r .\)
In particular in the cyclic case it is not necessary to know in advance the projective group of a test in this ball.
\end{proposition}
\begin{proof}
Indeed the order-three automorphism in \(\Gal(C/F)\) permutes the original three lines. The three new conjugate inducing characters are distinct, since the product of any two original ones still has height \(i>b\). They exhaust the possible nontrivial quadratic self-twists of \(Q_C\), by the dimension of its endomorphism representation. They are the three character lines of its trace-zero endomorphisms. Hence \(Q\) is primitive: a quadratic inducing character over \(F\) would give a fixed nontrivial one over \(C\), since a quadratic inside \(C\) would be unramified and cannot induce an odd Swan. The permutation quotient for \(Q\) is exactly \(\Gal(C/F)\), as the order-three action is faithful and in the nonnormal case an involution inverts it. This proves the common splitting assertion.

For the ball statement, put \(j=\lfloor b\rfloor<i\). The
odd numerator of \(4b=ru-2i\) makes \(b\) nonintegral.
After tame scaling the integral distance is at most \(i+j\).
We use Proposition~\ref{calcs:F3.11} only as a rank-two count.
Its proof uses the rank-two pair Swan, the companion bound,
Mackey restriction and norm-one units, independently of the
quartic maps in this section. The proof of \eqref{calc:306l} gives all tests to this distance from the fields \(\kappa_1\xi\) of height change \(\le j\). More explicitly it gives \(2q^{\lceil j/2\rceil}\) fields with the disjoint presentations through height \(i+\lfloor j/2\rfloor\), where \(q=|k_C|\). The Mackey and norm-one calculations use only \(j<i\), and give \(2(q-1)q^{i+j}\) tests at fixed determinant value on a uniformizer. The full compact count is the same by Proposition~\ref{calc:255vd}, using displacements beginning at \(rm-i-j\) if \(i+j\ge(rm+1)/2\). Thus these exhaust the ball.

By Proposition~\ref{calc:255vv} the same compact class is
lifted in either calculation. In the nonnormal case this means
first lifting to the cubic and then to its unramified quadratic.
The true test has the composed valuation sign of Step~3 of
Proposition~\ref{calcs:F2.8}, and the upper quartic norm
is unsigned. Over \(C\) choose the new inducing
field of character \(\kappa_a\xi\) as the first field for
\(Q_C\). Its break is \(i\), and its inducing ratio has height
\(i\), so a smaller self-twist is impossible. The fixed-pair
map there agrees with the old triple map by
Proposition~\ref{calc:255vu}, using that one field alone.
Thus the two arithmetic answers have identical restrictions
over \(C\). Wild irreducibility makes their quotient on the intertwining line a character of \(\Gal(C/F)\). The determinant excludes every such character in the cyclic case and leaves just the possible sign in the nonnormal case. This sign is unramified and therefore acts trivially at every even pair Swan and every scalar. The assertions follow from Proposition~\ref{calcs:F2.17}, since every minimizing pair Swan is odd. This argument does not remove that last sign in the nonnormal case.
\end{proof}

\begin{proposition}[Twists and duality of marked correspondences]\label{calcs:F2.22}\label{calc:255vy}
The two-sided nonsplit correspondences of Proposition~\ref{calc:255ut}, Proposition~\ref{calc:255vd} and Proposition~\ref{calc:255vt} extend to the full marked scalar-twist orbits and commute with simultaneous changes
\[
(\Pi,T)\longmapsto(\Pi\mu,T\mu),\qquad
(Y,T)\longmapsto(Y\mu,T\mu).
\]
For an induced marking, the pair of inducing fields is retained; for a primitive marking, the scalar-twist class of the test is retained. On these marked orbits the maps commute with contragredients, are independent of the additive character, and preserve all the individual and product comparisons already established.
\end{proposition}
\begin{proof}
We check equivariance of compact lift, including at a possible self-twist. A twist between minima has height \(<m/2\). Choose an ordinary coefficient \(C\) of \(\mu\) above half its height. The quadratic label at \(\gamma+C\) is \(\chi_E\mu_E\), with \(\mu_E=\mu\circ N_{E/F}\). Indeed the determinant is ordinary on the quadratic matrix group of grade \(a=(m+1)/2\), since terms beyond trace in the determinant reach ground order \(a\); on field elements the action is the norm. The chain and field are unchanged. The same \(C\) can be used at the tame lift: on the scaled ordinary subgroup, trace rounds into the old one and higher products reach beyond the original character height.

In the upper row take \(\beta+C,\gamma+C\). The shifted monic satisfies \(f_{\gamma+C}(\beta+C)=f_\gamma(\beta)\). In particular the \(y\)-coordinate, chain, and affine \(E\)-action on the two pairs in the basis \(1,b,y,by\) are unchanged, with just the scalar translation of its generator. The degree and filtration assertions use \(v_F C>-m/2\). On the \(E\)-linear part of \eqref{eq:calculation-85} the new raw trace term cancels the added scalar in the last term. The remaining change is exactly \(\mu(\det_F(1+X_B))\) by norm transitivity. On the ordinary group the scalar trace gives the determinant law directly. On \(1+\frP^m\) the same is true, since all higher determinant terms have ground order at least \(\lceil 2m/4\rceil\), strictly above the twist height. Thus the corrected operators and their distinguished line in \eqref{calc:257a} stay the same, and the whole new quartic label is \(\lambda_D(\mu\circ N_{D/F})\). This proves commutation with each norm lift, the signs of the quadratic label being unchanged.

In the lower row the relative input \(\rho\) in \eqref{calc:269b} stays the same. The scalar formula \eqref{calc:258a} gives its original centre at the shifted coefficient. For detail, use any further scalar coefficient \(X\) below depth \(m/2\). A true ordinary coefficient for the product differs from \(C+X\) by order at least \(-\lfloor m/4\rfloor\), by testing on the common lattice above \(m/4\). The resulting argument ratio at \(\gamma+C+X\) has \(E\)-order at least \(m-2\lfloor m/4\rfloor>u/2\), so is invisible to the relative centre. The ground restriction and these values suffice by \eqref{calc:269b}. At the minimizing tests the label changes \(\alpha\) stay the same. The additive normalizer \(z/f'(z)\) changes by \((\gamma+C)/\gamma\). Thus the central factor at \(\gamma+C\) in \eqref{calc:263a} cancels precisely the rescaling of each relative root. The bounded converse Proposition~\ref{calcs:E2.8} proves the assertion. It commutes with actual restriction.

Under rescaling the additive character by a unit \(v\), use \(\beta/v,\gamma/v\) with the same labels, respectively the same relative parameter: the trace laws are identical, the normalized relative character scales by \(v\), and \eqref{calc:263a} cancels the central rescaling. Under duality use \(-\beta,-\gamma\) and inverse labels. The trace laws invert, and complex conjugation of the unitary normalized overlap gives the inverse in \eqref{calc:257a}, after an unramified normalization if necessary. In \eqref{calc:269b} use the relative dual. Indeed the normalizer at \(-\gamma\) is unchanged and the central value at \(-1\) compensates the additive inversion in the relative functional equation of \eqref{calc:263a}. In \eqref{calc:258a} the same value is \(\omega_\Pi(-1)\). These operations commute with the lifts, including all valuation signs. Other additive conductors are obtained by the determinant and rank rescaling law of the factors.

For an induced pair the translated signed comparisons hold on both fields by moving the twist; the dual ones follow by the two functional equations, and the additive rescalings agree by the determinant. They hold also over the cofinal extensions by the lift checks. They identify the restriction to the first field by the odd scalar converse and then the extension by \eqref{calc:306a}. At residue size two use a cofinal odd unramified prime degree first, as in Lemma~\ref{calc:255ve}; the only ground ambiguity after equality over that extension is a character of the prime quotient, killed by the common determinant. For primitive data apply this equivariance over the splitting cubic, and over its normal closure if necessary. The unique choices in Proposition~\ref{calcs:F2.17} are preserved, since the projective group and restriction test for the extension are unchanged. This proves the assertions on minima, in both directions.

Finally two scalar translates returning to the minimum differ there by a twist of height \(<m/2\), by the strictly half-integral depth. Therefore extension along the orbit is well-defined on both sides and respects stabilizers. In the primitive case different minimizing representatives of the marked scalar class at the same source give the same map: on the cubic they have the identical inducing fields and Proposition~\ref{calc:255vv} gives the same lifted input. In the induced case this is already fixed-pair independence. This proves the stated scope of saturation.
\end{proof}

\subsection{Descent of the signed quotients}

\begin{lemma}[Signed variation from a common deep scalar]\label{calcs:F2.23}\label{calc:255vz}
Let \(A,B\) have ranks four and two over a dyadic field, and suppose that on \(I^{s+}\) they both act by the same scalar character, of last break \(h>s\). Thus both have pure slope \(h\). Let \(W\) be a virtual test of dimension zero with breaks
bounded by \(l\ge0\). If \(s+l<h\) and \(2l<h\), then
\begin{equation}\label{eq:calculation-245}
\fitmath{.86\linewidth}{w((A-2B)W)=1.}
\end{equation}
This signed identity imposes no restriction on the behavior
of either input below \(s\).
\end{lemma}
\begin{proof}
We can replace \(s\) by \(\max(s,0)\), as \(2l<h\).
Unramified twists of individual summands may be used to work
with finite image. Indeed each ordinary tensor summand has
slope \(h\), so the contributions of an unramified twist
cancel against the dimension-zero factor on the other side. The assertion for a pair of rank-two inputs with difference \(A_1-A_2\) holds as well.

By \cite[4.6]{DeligneHenniart} the test can be replaced by \(\lambda-1\), \(\lambda=\det W\), since the difference has trivial determinant. If the common restriction extends to a ground line \(\chi\), remove it from the two sources. The result follows from 4.9 against \(\chi\), since the residual difference has dimension zero and breaks \(\le s\). This covers in particular a line constituent of either input.

\proofstep{1}{Rank two against rank two}\hypertarget{proofstep:6665336}{} We first establish the corresponding comparison between two rank-two sources.  Remove a common scalar \(\chi\) making the first source scalar-minimal, of depth \(t\). If \(t\le s\) the preceding argument applies. Otherwise the second twisted source has the same depth \(t\) and scalar top. The scalar-minimal first one has odd Swan \(2t\): the integral positive minimal case has distinct top characters. Thus both are scalar-minimal after removal, with odd Swan. Also \(t\le h\) and \(\chi\) has height \(\le h\).

We use conductor-one additive normalization, and ordinary quadratic coefficients \(\gamma_1,\gamma_2\) of these two minimal classes. Write \(g_a(X)=N(X+\gamma_a)\). The two minimal sources have pair Swan \(\le4s\), since their tensor with dual is trivial above \(s\). Use the conductor comparison in the proof of Lemma~\ref{calcs:E1.11}, which uses only tame restriction and the dihedral pair. Write \(m=2t,\ a=(m+1)/2,\ z_i=\varpi^a\gamma_i\) and
\[
 v=\min\{2v_F(\Tr z_1-\Tr z_2)-1,\,
          2v_F(Nz_1-Nz_2)-2\}.
\]
For \(v\ge a\) we may take the same compact coefficient. For \(v<a\) the pair Swan is \(2m-v\), so \(v\ge4(t-s)\). Dividing the two differences by \(\varpi^a,\varpi^{2a}\), respectively, shows that the linear and constant terms of \(g_1-g_2\) have valuations at least \(v/2-t,\ v/2-2t\).

Let \(C\) be a common ordinary coefficient of \(\chi\) on grades \(>h/2\), zero for a tame twist. The individual variation on adjoining \(\lambda\) to each original source is
\(\lambda(g_a(C))^{-1}.\)
For \(h=t\) this follows by scalar translation of the odd quadratic type and its standard formula. For \(h>t\) apply the upper scalar formula at the two lines \(\chi,\chi\lambda\) with identical \(C\). The two Tate variations give \(\lambda(C)^{-2}\), cancelling the normalizing \(C^2\) in the norm argument. Equivalently the ordinary matrix group at depth strictly above \(h/2\) has coefficient \(C+\gamma_a\), and the change of determinant character is constant on the entire dual coset. We have \(v_F g_a(C)=-2h\), since \(t\) is strictly half-integral. The two arguments have relative agreement of order at least
\(h-t+v/2\ \ge\ h-s+(t-s)>l\)
in the displaced case. This proves the rank-two assertion.

\proofstep{2}{Rank-four reduction to rank two}\hypertarget{proofstep:6667575}{} Return to \(A\) of rank four.  First suppose \(A=\Ind_{H/F}A_0\) from a quadratic extension with character \(\kappa\). Its break \(j\) is \(\le s\), by the scalar restriction and permutation of the two blocks. There is an exact virtual decomposition
\(A-2B=\Ind_{H/F}(A_0-B_H)+B(\kappa-1).\)
The second summand against \(\lambda-1\) contributes one by 4.9, since \(j+l<h\). For the first apply dimension-zero induction and the rank-two assertion over \(H\). The bounds persist under the inverse Herbrand function by convexity and its value zero at zero. The common scalar and its last break restrict by the same function, since \(h>s\ge j\). The unramified case uses the identity function on positive breaks.

In general take an odd-index Sylow restriction in a common finite quotient as in the scalar perturbation calculation. The field is tame, since wild inertia is a normal 2-group. In the resulting 2-group a rank-four representation without a line constituent either splits into two rank-two representations or is induced from rank two at index two. For the latter fact take a noncentral abelian normal subgroup in the faithful nonabelian image (adjoin to the centre a lift of a nontrivial central element modulo the centre); its weight spaces are permuted transitively, and the inertia subgroup of one is contained in a subgroup of index two. Thus the asserted equality holds after restriction, for all low lines there, with the scaled bounds and trace additive character.

For descent the relative variation on lines of height \(\le l\) is a character by 4.6, using the product of two line differences; it is trivial on unramified changes. On the tame part, let \(M\) denote the Sylow field and
test all tame \(\eta\) on \(M\). Dimension-zero induction
replaces \(\eta-1\) by \(\Ind_{M/F}\eta-\Ind_{M/F}1\),
a tame difference with determinant \(\eta|_{F^\times}\)
by transfer. By \cite[4.6]{DeligneHenniart} this has the
same variation as \(\eta|_{F^\times}-1\). All ground tame
characters occur since \(F^\times/U_F^1\) embeds into
\(M^\times/U_M^1\) and characters extend. The remaining character has two-power order. At a pulled-back line the relative variation is the odd degree power by induction and 4.9 applied to the tame permutation minus its degree and the line difference against either source. This proves \eqref{eq:calculation-245}.

\proofstep{3}{Relative variations at the nonsplit minimum}\hypertarget{proofstep:6669725}{}  Write
\(s_0=(2m+u)/8,\qquad d=m/2,\qquad d-s_0=\delta/8 .\)
For the induced marks under consideration \(Y T^\vee=\Ind_{P/F} Z\) has single break \(s_0\): \(D> L\ge i\) in \eqref{calc:253c}. For primitive marks the same holds after the projective splitting extension and hence over the ground. In particular \(Y,T\) have identical scalar action above \(s_0\). For every ground scalar \(\mu\), take \(h=\max(d,\Sw\mu)\) in \eqref{eq:calculation-245} with \(A=Y\mu,\ B=T\mu\). The two ranks thus have identical relative variations at every base, with no possible quadratic factor.

More generally take any ramified quadratic testing field \(P_*/F\) of break \(j_*\), and put \(s_*=\psi_{P_*/F}(s_0)\) in upper numbering. For a dual inducing line \(\theta\) suppose \(T_{P_*}\theta\) has a break \(h_*>s_*\) on the common scalar group. Then
\begin{equation*}
\fitmath{.86\linewidth}{\frac{w_F(Y\Ind(\theta\lambda))}
      {w_F(T\Ind(\theta\lambda))^2}
 =
 \frac{w_F(Y\Ind\theta)}
      {w_F(T\Ind\theta)^2}
 \quad
   \big(\Sw\lambda<\min(h_*/2,h_*-s_*)\big).}
\end{equation*}
This is \eqref{eq:calculation-245} over \(P_*\) and rank-zero induction. In particular \(\lambda\) need not descend to the ground. This assertion concerns arithmetic variation; the individual signs of the relative factors are still undetermined by their squares.
\end{proof}

\begin{lemma}[Descent of signed quotients on a minimizing ball]\label{calcs:F2.24}\label{calc:255wa}
In the nonsplit problem, suppose \(YT^\vee\) is wild-irreducible of Swan \(2m+u\), and fix a corresponding compact presentation at a test \(T\) of odd Swan \(m\). Let \(0\le p\le\lfloor u/2\rfloor\). If the arithmetic and compact signed roots, divided by their values at \(T\), agree on the ball \(S(T,Q)\le m+p\) over unramified extensions of degrees \(2n\) for arbitrarily large odd primes \(n\), using actual restrictions, the specified compact lifts and trace characters, then their signed quotients agree on the ground ball. The ground normalization may be restricted as described below to representatives of every tame and unramified twisting orbit. This is descent of quotients, not of an absolute unramified sign.
\end{lemma}
\begin{proof}
We work with quotients by the value at \(T\) in each residue
extension. Use trace characters and actual restrictions on the
arithmetic side. On the compact side use the norm lifts in
Propositions~\ref{calc:255vb} and~\ref{calc:255vv}, and relative
restriction below \(m\). As in Lemma~\ref{calc:255uu}, regularity
means that to fixed precision the residue coordinates are polynomial
after allowing inverse Frobenius, and character evaluations are
polynomial trace phases. The proof requires this description in
the same free variables over the ground residue field and its
extensions. We first construct it over an auxiliary tame field of
odd degree, then return to the ground variables. We keep the
normalization at the origin throughout.

\proofstep{1}{Regular evaluation and recovery of quadratic types}\hypertarget{proofstep:6673844}{} 

1. For a regular family of odd quadratic types of fixed Swan, take a companion polynomial with fixed leading uniformizer norm, regular character on principal units, constant residue action in comparison with the origin, and regular ratio of the values at the coefficient. Here and below the fixed residue actions over extensions are normed. Evaluations at field elements of fixed valuation and leading digit have regular ratios: divide by the appropriate power of the coefficient and ground uniformizer to reach a unit, then divide out the residue. We use ground central actions with the same convention. If needed one may prescribe the value on the quadratic uniformizer itself instead of at the coefficient. Transport between representatives of the same ordinary class is regular, since the field multiplier is transferred by its affine coordinates and the matrix ratio lies in the ordinary group. This includes a change of polynomial of normalized displacement at least \(a=(m+1)/2\). The ordinary correction is its matrix trace phase. The extension procedure of Lemma~\ref{calcs:F1.21} works also with the quadratic multiplication law varying polynomially: at each successive unit grade only the commutative polynomial cocycle of the section is used, and its coefficient reduction there includes the parameter variables. One may adjust the extension to a prescribed origin by extending the residual lower character one grade at a time, specifying its additive digit at the origin.

The signed pair of two such families of common odd Swan
\(m\), at constant positive distance \(q=S-m<m\), has regular
ratio. On the arithmetic side we use the individual rank-two
comparisons of Propositions~\ref{calc:303c} and~\ref{calc:303e}.
In the first case below the normalized uniformizer monics
differ at order \(2+v\), with \(1\le v<a\), so the companion
distance in Proposition~\ref{calc:303e} is between \(3\)
and \(a+1\). In the second case the ordinary group is common.
In particular this use of signed factors also covers primitive
quadratics over a field of nonsquare residue size. This assertion is on a whole affine parameter space over all residue extensions. For \(q\ge a\), the displacement is \(v=m-q\), strictly below \(a\); its leading digit is fixed. Indeed a polynomial in the perfected coordinates with no zero over the algebraic closure is constant, after clearing the inverse Frobenius. Impose the normalized agreement above \(q/2\) by \eqref{eq:calculation-196}, since \(2(\lfloor q/2\rfloor+1)+v>m\) and \(2(\lfloor q/2\rfloor+1)\ge a\). The displacement stays fixed to leading order. In \eqref{eq:calculation-89} both field arguments have fixed valuation and leading digit. At the even middle grade \eqref{eq:calculation-90} has fixed nondegenerate polar by that same leading digit. Here is the sign calculation in each residue extension.
Write \(G_t(y)\) for the summand at parameter \(t\),
with \(G_t(0)=1\). Its polar
\[
 B(y,z)=G_t(y+z)/(G_t(y)G_t(z))
\]
is independent of \(t\). Thus \(G_t/G_0\) is an additive
character, uniquely \(B(\,\cdot\,,z_t)\). Extract its
binary trace coefficient by Lemma~\ref{calcs:F1.21} and
divide by the fixed nonzero residue multiplier in the
polar pairing. This gives \(z_t\) in regular digits. Then
\[
 G_t(y)=G_0(y+z_t)/G_0(z_t),\qquad
 \frac{\sum_y G_t(y)}{\sum_y G_0(y)}=G_0(z_t)^{-1}.
\]
The denominator sum has squared modulus the residue size
by orthogonality against the polar. This computes the
unsquared ratio in that extension, independently of the
absolute sign of the initial sum.

For \(0<q<a\) use a common ordinary representative.
The common-group formula of Proposition~\ref{calc:303c},
written as in \eqref{calc:268b}, uses the quotient character
of exact height \(q\), the second central character at \(-1\)
and the evaluation at the common coefficient. The sign is
therefore an evaluation on a principal unit in residue
characteristic two. The top digit of the quotient character is regular and
nowhere zero, hence constant. Choose its ordinary coefficient
\(c\) above \(q/2\) by trace duality and factor off the
evaluation and additive phase there. For \(q=2l\) write the
remaining summand as \(\psi^\circ(c x)/\Theta(1+x)\) for the
quotient \(\Theta\) and \(x\) of grade at least \(l\).
Its polar is \(\psi^\circ(cxy)\), since
\(xy/(1+x+y)\) and \(xy\) agree above grade \(2l\).
Thus the same translation gives its regular signed ratio. The normalized additive law uses the coefficient of the uniformizer in the product with that uniformizer, so the residue pairing is fixed even when the quadratic field moves. All the dualities here can also be taken in the two affine basis coordinates: the leading pairing at complementary grades is multiplication by a fixed nonzero residue, and successive subtraction gives all the required digits. A central evaluation at \(-1\) uses the principal law. This proves the pair assertion in both cases.

2. For an odd quadratic family of Swan \(r\), regular ratios of all scalar standards at characters of height \(<r/2\), together with regular determinants, recover regular ordinary types as above. We take the ratios to the untwisted value at the origin,
jointly in the family and scalar parameters, including
shallow changes. Dividing by the ratio at the same family
point with trivial scalar gives the variation at that point. Take the testing characters trivial on residue units and the chosen uniformizer. In conductor-one normalization put \(k=\lfloor r/4\rfloor\). On twists of height \(\le k\) the standard variation is evaluation at the inverse coefficient norm by \eqref{calc:287c}, or the strict twisting formula. Thus the norm is recovered modulo relative order \(>r/4\), given its leading digit. The latter is fixed here by common top ordinary agreement, or one may include tame probes. Explicitly, in recovering digit \(l=1,\ldots,k\), give the top character of height \(l\) arbitrary residue coefficient \(z\), extending regularly by Lemma~\ref{calcs:F1.21}. Divide out the known preceding digits. The residual evaluation is the additive trace pairing of \(z\) with the desired digit. Its coefficient is regular. To see this, collect the powers of \(z\) in the doubling orbit of one by trace Frobenius and character orthogonality, as in Lemma~\ref{calcs:F1.21}; terms independent of \(z\) cancel. This recovers the digit over all extensions. Equivalently reduce first to a binary polynomial trace since this evaluation has order dividing two. The trace of the coefficient is read on ground units of orders \(>r/4\) from the determinant. To check the precision, let \(p,n\) denote the trace and
norm of the coefficient. The recovered values satisfy
\[
 v_J(\Delta p)\ge-k,\qquad v_J(\Delta n/n)\ge k+1 .
\]
In the monic of \(z=\varpi_J^a\gamma\), \(a=(r+1)/2\),
the relative weights of the two errors are at least
\(r-2k\) and \(2k+2\), respectively. Their minimum is \(a\)
for both \(r=4k+1\) and \(r=4k+3\). Thus a truncation at
these precisions gives a genuine ordinary representative by
the companion calculation following \eqref{calc:287b}. This
includes \(r=1\), when only the leading norm digit is needed.

The value at the coefficient is given by the untwisted standard
and the trace phase. For the full principal action write
\(E/J\) for the moving quadratic, \(\gamma\) for its coefficient,
\(a=(r+1)/2\) and \(n=N_{E/J}\gamma\). For every
\(C\in\pp_J^{1-a}\) extend
\[
 1+x\longmapsto\psi_J(Cx),\qquad x\in\pp_J^{k+1},
\]
by Lemma~\ref{calcs:F1.21}, with trivial residue and uniformizer
values. Here \(\psi_J\) has conductor ideal \(\pp_J\).
This is a character since \(2(k+1)\ge a\), of height at most
\(a-1\) after extension. Even where its height drops, the
coset proof of \eqref{calc:287c} applies with this same \(C\).
Indeed on the period-two radical of grade \(a\) the trace has
order at least \(\lceil a/2\rceil=k+1\), and the determinant
has order at least \(a\). Thus only the stated linearization
is used. The norm of \(\gamma+C\) has the same order and
leading digit as \(n\).

For \(x_0+x_1z\in U_E^1\), \(z=\varpi_J^a\gamma\), put
\[
 c=x_0+x_1\Tr_{E/J}z,\qquad
 C=-x_1\varpi_J^a n/c .
\]
Then \(c\in U_J^1,\ v_J C\ge1-a\), and
\(x_0+x_1z=c(1+C/\gamma)\). Indeed \(n/\gamma=\Tr\gamma-\gamma\).
Writing \(\alpha_C\) for the extension just chosen,
\eqref{calc:287c} gives the following field label for the quadratic type \(T_J\).
\[
 \xi(x_0+x_1z)=\xi(c)\,\psi_J(2C)\,
   \frac{w_J(T_J)}{w_J(T_J\alpha_C)}
   \,\alpha_C(n+C\Tr\gamma+C^2)^{-1}.
\]
Here \(\xi(c)\) comes from the determinant. Changing the
extension multiplies the two last factors by reciprocal
values, by the same formula. All inputs are regular also
at \(C=0\). If the raw additive character was used, first rescale by the determinant. All claims of regularity concern ratios, so the fixed initial type can always be retained at the origin. Fixed principal characters, including ones on a varying argument in the original algebra, use the unramified norm rule. Residue and ground valuation actions needed here come from the determinant. In particular, the calculations require no choice of a square root of a moving standard.

\proofstep{2}{Parametrizing the compact ball}\hypertarget{proofstep:6680141}{}  We use the ordinary polynomial of \(T\). For \(p<a\) vary its label by all principal characters through height \(p\), in affine coordinates given by successive additive digits as above. For \(p\ge a\) allow also every affine polynomial displacement of order \(\ge m-p\), with arbitrary principal label extending the ordinary character. These are precisely the ball conditions by \eqref{calc:268b}, \eqref{calc:270d}. Unnecessary higher polynomial digits can be fixed. Choose fixed values on residue lifts and the normalized uniformizer relative to the initial presentation; this costs at most a tame and unramified twist since the quadratic residue norm is squaring and the uniformizer has norm of valuation one. Over residue extensions use the true lifted initial values, including any unramified sign. Thus there is a full affine family with the given origin. In the lower row the compact ratio is regular by \eqref{calc:267a} and the odd relative quadratic scalar formula: all shifts have height strictly below \(u/2\). In the upper row use the normalized representative above \(u/4\) from \eqref{eq:calculation-196} and \eqref{eq:calculation-210} for one test (the single quotient furnished by \eqref{calc:262a}). The variable quartic argument is principal and the testing argument has fixed leading digit from the dominant affine term. This also gives regular ratios at even residue degrees: the possible valuation signs are the same at the two endpoints.

\proofstep{3}{Arithmetic evaluation after tame induction}\hypertarget{proofstep:6681628}{}  Choose an odd tame field \(M\) as in \eqref{calc:243a} over which \(Y\) is induced from a ramified quadratic \(H/M\) of break \(j\). First work over \(M\) and all its unramified extensions, writing \(m,u\) for the scaled letters. We may use the full scaled ball with \(S(T,Q)\le m+\lfloor u/2\rfloor\). Indeed \(T\) is scalar strictly before \(s=(2m+u)/8\), by the least-break calculation or the primitive triple. Each \(Q\) in the ball agrees with this scalar already on a group strictly before \(s\). Otherwise the normalized restrictions would be disjoint below \(s\), giving \(S(T,Q)\ge4s\), contrary to the strict bound. Here one uses Clifford theory as in \eqref{calc:249a}, including the scalar character on a left neighborhood of \(s\). Thus \(YQ^\vee\) is trivial above \(s\) and pure of slope \(s\): on the group at \(s\) its action is that of \(YT^\vee\). The denominator eight gives irreducibility by integrality of Swan. The same argument works after every unramified extension.

Write, as in \eqref{calc:242a},
\begin{equation*}
\fitmath{.987\linewidth}{Y=\Ind_{H/M}(\nu V),\quad
     h(\nu)=m-j,\quad \Sw_H V=r<2(m-j),\quad r\ \text{odd},
                    \qquad U_Q=Q_H/\nu .}
\end{equation*}
We have \(j<m/2\) and
\begin{equation}\label{eq:calculation-247}
\fitmath{.86\linewidth}{S_H(V,U_Q)=2m+u-4j,\qquad
   \Sw_H U_Q=r,\qquad
               0< 2m+u-4j-r<r .}
\end{equation}
Indeed induction shows the tensor on \(H\) is irreducible and has the displayed odd Swan. Consequently \(U_Q\) is irreducible; unequal slopes would give an even pair Swan. The upper bound follows from oddness and the common depth. The distance cannot be zero: that would give agreement on wild inertia by the ordinary group and \eqref{calc:268b}, impossible for this irreducible positive-slope tensor. In particular \(2j+r>m+u/2\).

For every line \(\lambda\) on \(H\) of height \(<r/2\) set
\(R_\lambda=\Ind_{H/M}(\nu/\lambda).\)
Put \(A=m-j>j\). Since \(r/2<A\), the inducing line
retains height \(A\), so \(R_\lambda\) has odd Swan \(m\)
and is irreducible. Indeed a reducible induction would have
two line constituents of equal height. We recover its data
by Step~1(2) using Tate sums on the fixed field \(H\), before using any
comparison involving \(U_Q\).

Let \(\mu\) range over the scalar probes of \(M\) of height
\(<m/2\). Take trivial residue and uniformizer actions in
both free principal families \(\lambda,\mu\), treating tame
twists separately. Put
\[
 \epsilon=\lambda^{-1}(\mu\circ N_{H/M}),\qquad
 \psi_H=\psi_M\circ\Tr_{H/M}.
\]
Then \(\epsilon\) kills \(U_H^A\). For \(x\in\pp_H^A\)
the two increments \(\Tr x,Nx\) in \(N(1+x)\) have orders
at least \((m+1)/2,A\), respectively, by the trace ideal.
Take a fixed raw midpoint \(c_0\) of \(\nu\) above \(A/2\).
As \(\psi_H\) has conductor ideal \(\pp_H^{1-j}\),
\(v_Hc_0=-m\). On \(v_Hx\ge l=\lceil A/2\rceil\) write
\(\epsilon(1+x)=\psi_H(bx)\) with \(v_H b\ge1-m\).
Indeed \(2l\ge A\), so this law is additive, and its dual
digits on the fixed lattice are regular by Step~1. Take
zero at the trivial perturbation. Induction and the Tate
sum give
\[
 \frac{w_M(R_\lambda\mu)}{w_M(R_1)}
   =\frac{w_H(\nu\epsilon,\psi_H)}{w_H(\nu,\psi_H)}
   =\frac{\psi_H(b)}
          {\nu(1+b/c_0)\,\epsilon(c_0+b)} .
\]
To see the sign, center the two sums at \(c_0+b,c_0\).
For odd \(A\) there is no middle sum. For even \(A\)
the ratio of the two centered summands on grade \(l\) is
\(\psi_H(bx)/\epsilon(1+x)=1\) pointwise. The common
induction constant cancels. All moving unit arguments have
fixed leading digit even when the perturbation drops in
height. This proves regularity of the scalar family jointly
in \(\lambda,\mu\). The determinant ratio is
\(\lambda^{-1}|_{M^\times}\). Taking \(\mu\) tame, with
the same \(b\) as for \(\mu=1\), reads the inverse value
of \(\mu\) at \(N_{H/M}(c_0+b)\). By \eqref{calc:287c}
the leading norm digit is therefore fixed. This proves the
required ordinary recovery for every \(j<m/2\). Under
unramified extension the embedded \(c_0\) still works,
since the norm of \(1+x\) above \(A/2\) equals
\(1+\Tr x\) modulo grade \(A+1\). For a normed perturbation
the same calculation works at grade \(l\) itself, since
\(\epsilon\) kills grade \(A\). New perturbations upstairs
use the entire dual lattice there.

Now
\begin{equation}\label{eq:calculation-248}
\fitmath{.86\linewidth}{S_M(Q,R_\lambda)=2j+r,\qquad
      w_M(QR_\lambda^\vee)=\lambda_{H/M}(\psi_M)^2
                         w_H(U_Q\lambda,\psi_M\Tr).}
\end{equation}
The distance \(p_H=2j+r-m\) lies strictly between zero
and \(m\), by \eqref{eq:calculation-247}. Thus Step~1(1)
applies to \(Q,R_\lambda\). The induction constant cancels
in ratios and \(\det U_Q=(\det Q)_H\nu^{-2}\) is known.
For the scalar recovery of \(U_Q\) take a conductor-one
character \(\psi_H^\circ\) with
\(\psi_H(x)=\psi_H^\circ(s_H x)\), \(v_Hs_H=j\).
The change of additive character uses just the determinant.

We give the leading norm calculation also for a moving
mark, without using \(V\). Let \(n_Q\) be the coefficient
norm of \(U_Q\) for \(\psi_H^\circ\). A tame line on \(H\)
is uniquely \(\lambda=\mu\circ N_{H/M}\) with \(\mu\) tame,
since the norm has valuation degree one and squares residue
units. Then \(R_\lambda=R_1\mu^{-1}\).
In \eqref{eq:calculation-248} the variation on the right
is \(\lambda(n_Q/s_H^2)^{-1}\) by \eqref{calc:287c}.
On the left it is \(\mu(B_Q)^{-1}\), as follows.

If \(p_H\ge a=(m+1)/2\), let \(G_1\in E_1\) be the
ordinary coefficient of \(R_1\), and \(g_Q\) the monic
of the coefficient of \(Q\). Impose agreement from grade
\(l'=\lfloor p_H/2\rfloor+1\) as in \eqref{eq:calculation-196},
since \(2l'+m-p_H>m,\ 2l'\ge a\).
This leaves the leading displacement of order \(m-p_H<a\)
unchanged. The tame twist changes only the second field
action in \eqref{eq:calculation-89}, giving
\(B_Q=N_{E_1/M}(g_Q(G_1))\).
If \(p_H<a\), use a common ordinary coefficient \(\gamma\)
in \(E\). Let \(c_\Theta\) be an ordinary coefficient of
the quotient of the labels of \(Q\) and \(R_1\), in that
order, for the character in \eqref{calc:268b}. There the
coefficient evaluation contributes
\(\mu(N_{E/M}\gamma)^{-1}\) and the Tate factor contributes
\(\mu(N_{E/M}c_\Theta)^{-1}\). The sign at \(-1\) is
unchanged. Hence \(B_Q=N_{E/M}(\gamma c_\Theta)\).

In both cases tame characters give
\[
 N_{H/M}(n_Q/s_H^2)\equiv B_Q\pmod{U_M^1},
 \qquad v_M B_Q=-m-p_H=-r-2j .
\]
This determines the leading norm digit over \(H\) by the
same norm isomorphism. It is constant by the fixed leading
displacement or top quotient digit of Step~1(1). In
particular, when \(r=2m-3j\) we have \(p_H=m-j>m/2\).
A trace change of weight \(k>j\) and changes at distance
\(<p_H\) preserve the leading displacement and hence the
digit before a second residual representation is chosen.

The result gives a regular presentation of \(U_Q\), including its principal label, without solving a family of ramified splitting-field equations. A final application of the first calculation, now to \eqref{eq:calculation-247}, proves regularity of
\begin{equation*}
\fitmath{.987\linewidth}{w_M(YQ^\vee)/w_M(YT^\vee)
                       =w_H(VU_Q^\vee)/w_H(VU_T^\vee).}
\end{equation*}
All fixed linear and quadratic data in \eqref{eq:calculation-248} restrict by unramified norm on units. The variable valuation ratios at a fixed odd quadratic Swan are unaffected by the common unramified sign. Thus the calculation is uniform in the parity of the residue degree.

\proofstep{4}{Descent to the ground coefficient variables}\hypertarget{proofstep:6685816}{}  Under the odd tame restriction \(M\), the ground arithmetic quotient is raised to \([M:F]\): the tame permutation correction has unramified determinant, hence identical values at the two equal Swans, by the tame twisting law. This also holds over the indicated residue extensions disjoint from \(M\). In pulling back the compact family of quadratic tests to \(M\) one uses the embedded coefficient and norm labels on principal units. We use the uniform tame lifting lemma in the proof of Proposition~\ref{calcs:A1.1}. Its sign depends only on the extension and valuation parity and cancels in ratios at fixed odd level. In particular the full valuation ratio can be evaluated at the same embedded coefficient. For the variable compact family the norm on field elements is the determinant of multiplication in a fixed integral basis of the tame extension. Thus the finite digit operations use just the coefficient polynomials and inversion of units with fixed nonzero leading digit. On the scaled ordinary group the trace rounds into the original subgroup and higher norm products are above the original height. Thus the original variables give regular ratios over \(M\) as well. Here is a precise way to substitute. We first use the full affine family over \(M\) to see constancy of all nonzero leading digits, including in \eqref{eq:calculation-248}. Put \(k=k_F\), \(f=[k_M:k]\) and let \(k_d/k\) have degree \(d\).
For \(d=1\) or \(d=2n\) with \(n\) a sufficiently large odd prime,
\(\gcd(f,d)=1\) because \([M:F]\) is odd. Thus
\[
  k_M\otimes_k k_d=k_{fd},\qquad
  \operatorname{Tr}_{k_{fd}/k_d}(c x)
     =\operatorname{Tr}_{k_M/k}(c)\,x
       \quad(c\in k_M,\ x\in k_d).
\]
The same base change holds for the unramified integer rings
at every fixed Witt length. Expand the moving coordinates in a
fixed basis of \(k_M/k\). The multiplication, norm and trace
matrices then have fixed structure constants over \(k\). For
a dual digit, test each basis direction with an arbitrary
\(k_d\)-multiplier and invert the fixed trace matrix. This also
recovers the successive character parameters of the normed labels
and permits the middle translation. In particular these operations
require no field automorphism whose exponent varies with \(d\).

Write \(A_d\) and \(C_d\) for the arithmetic and compact
quotients by the respective values at \(T\) in residue degree
\(d\). Put \(c=[M:F]\). Thus \((A_d/C_d)^c\) is one
polynomial trace phase in the free ground digits, with value
one at the origin in every degree. Here is the one-variable
application of Lemma~\ref{lem:bounded-diff}(3) that suffices.
Fix any ground digit vector \(x\). On the line
\(z^{2^e}x\), with \(e\) large enough to clear inverse
Frobenius powers, subtract the exponent at zero. Under the
absolute trace the result has the form
\[
 \sum_{\ell>0,\ \ell\ {\rm odd}} a_\ell[z]^\ell
       \pmod {2^b},\qquad a_\ell\in W(k).
\]
Indeed each factor of two in an exponent can be moved to
the coefficient by inverse Witt Frobenius. There are no
negative powers of free coordinates. For
\(|k_d|=2^N\) sufficiently large the frequencies
\(\ell 2^j\bmod(2^N-1)\), \(0\le j<N\), are all distinct.
A collision would give equality of two bounded odd indices
after a doubling shift of at most \(N/2\), first modulo
\(2^N-1\), then in the integers. Fourier inversion on
the nonzero Teichm\"uller lifts divides by the odd number
\(2^N-1\). The hypothesis in degree \(d=2n\) therefore
kills each \(a_\ell\) modulo \(2^b\), already over \(W(k)\).
Evaluating at \(z=1\) over \(k\) gives
\((A_1/C_1)^c=1\) at \(x\), even when some coordinates
vanish. Subtraction at the origin is essential since even
degrees alone cannot detect a constant minus sign.

\proofstep{5}{Removing the odd degree}\hypertarget{proofstep:6689122}{}
For the present assertion take \(d=2n\) with \(n>c\)
among the given primes. For any normalized ground test \(Q\)
its actual restriction \(Q_d\) is in the normalized family
of Step~2. Indeed the two quadratic field labels at \(Q,T\)
lift by norm with the same sign on their respective
uniformizers by Proposition~\ref{prop:tamelabel}. Their
residue actions lift by norm, and the principal characters
are free in that family. We need no identification of the
new digit vector with \(x\). Unramified induction at equal
rank and Swan gives
\[
 A_1(Q)^d=A_d(Q_d)=C_d(Q_d).
\]
The first equality cancels the common induction sign, and
the second uses the comparison upstairs. Both \(C_d(Q_d)\)
and \(C_1(Q)\) have two-power order by Step~2. Thus
\((A_1(Q)/C_1(Q))^d\) has two-power order and is killed by
the odd integer \(c\). It is one, and \(\gcd(c,d)=1\)
finishes the normalized comparison.

We record also the removal of an odd power when only a
specialized identity is available, as in the comparison of
recursive coefficients across induced marks. This argument
does not assume agreement on an entire ball in even degrees.
The two ground arithmetic tensors have the same tame twisting class. Over \(M\) this follows by taking every tame twist there and using \eqref{eq:calculation-247}: on \(H\) it simply changes the testing label by a tame norm character. The argument of that character has the same valuation and leading digit throughout the family, by \eqref{eq:calculation-89}, or by \eqref{calc:268b} and the Tate leading digit in the common group. The middle translation is unaffected. For a direct descent take all tame \(\xi\) of \(M^\times\). By induction in dimension zero the variation for a ground tensor \(W\) is its twist by the virtual tame representation \(\Ind\xi-\Ind1\). Its determinant is \(\xi|_{F^\times}\) by transfer. \cite[4.6]{DeligneHenniart} therefore evaluates this variation at the ground tame twisting class viewed in \(M^\times/U_M^1\), in the common reciprocity convention. Equality for every \(\xi\) identifies the ground classes since \(F^\times\cap U_M^1=U_F^1\). Thus a common tame or unramified twist does not change the arithmetic quotient. Normalize the determinant of \(YT^\vee\) to two-power order by such a twist. The other determinant then has two-power order as well, since the quadratic test determinants differ by a two-primary character: residue actions are fixed, and at the ground uniformizer the two chosen field uniformizer values cancel, leaving just principal units by the fixed leading norm.

If a quotient of normalized arithmetic ratios has finite
order, that order is a power of two. The tensors are
wild-irreducible by Step~3. An automorphism fixing the dyadic
roots of unity preserves the character on the finite wild
image. The resulting wild intertwining line gives a character
of the tame quotient, of order dividing eight by the normalized
determinants. It is unramified since tame inertia has odd
finite quotients. Local-constant equivariance and the unramified
twist formula therefore change each ratio by a two-power root
of unity. Take an automorphism inverting the odd roots of unity
and fixing the dyadic ones. The odd part of a finite-order
ratio now equals its inverse and is trivial. The compact
ratios are already two-primary by Step~2. In particular, if
a quotient of normalized discrepancies is killed by an odd
power, its arithmetic part has finite order and this argument
removes that power.

For unrestricted residue and valuation actions, twist the test by a tame or unramified character. Both arithmetic and compact variations are independent of the member of the ball: on the compact side use the fixed leading endpoint of \eqref{calc:262a}, or \eqref{calc:267a}; on the arithmetic side use the twisting class just proved. It remains to compare the two variations at the origin.
For an unramified change the exponents agree by the common
Swan and rank. Choose a residue character \(\mu\) trivial on
the uniformizer. Its variation on each side has odd order
dividing \(|k_F|-1\), by the tame twisting law and the compact
endpoint. At the norm pullback of \(\mu\) over degree \(2n\)
these variations are their \(2n\)-th powers. On the arithmetic
side the unramified signs cancel at the two equal Swans, and
on the compact side the arguments embed unchanged and the
valuation signs cancel. The hypothesis at these two tests
therefore kills the quotient of the variations to power \(2n\).
Take \(n>|k_F|-1\) among the given primes. Coprimality proves
the equality on the ground, including the case \(|k_F|=2\)
where the residue character is trivial. This proves the
unrestricted assertion. If one tests only normalized
representatives upstairs, the same conclusion follows with
the tame variations at the origin supplied separately.
\end{proof}

\begin{corollary}[The remaining sign under a primitive change of mark]\label{calcs:F2.25}\label{calc:255wb}
All the conclusions of Proposition~\ref{calc:255vx} for a cyclic cubic hold also for a nonnormal cubic. In particular the two-sided maps coincide and give the signed comparisons on the entire scalar-translate family of each indicated \(Q\), including the minimizing translates.
\end{corollary}
\begin{proof}
Let \(J,C\) be as in Proposition~\ref{calc:255vq}, using the scaled letters \(m=3i,\ b=(u-2i)/4\) on \(J\). The answer \(Y\) from \(T\) restricts on \(C\) to the canonical triple answer and on \(J\) gives the individual inductions from the fixed projective field of \(T_J\). These two facts hold simultaneously by Proposition~\ref{calc:255vt}, even if the choice over \(J\) involved the quadratic correction there. Write \(\kappa\) for this inducing character on \(J\).

Over \(C\) and after every sufficiently large odd prime residue extension the signed comparison holds throughout
\begin{equation}\label{eq:calculation-249}
\fitmath{.86\linewidth}{S(T_J,A)\le m+i+\lfloor b\rfloor,}
\end{equation}
where the parameters are restricted to the field in question. Indeed Lemma~\ref{calc:255ve} preserves the canonical triple answer, Proposition~\ref{calc:255vu} gives the weak fields, and the truncated \eqref{calc:306l} count in Proposition~\ref{calcs:F2.21} gives this entire ball. The compact lifts agree by Proposition~\ref{calc:255vv}.
Here are the valuation signs in this use of transitivity.
In any two unramified steps of degrees \(d,e\), the field
label of an odd quadratic test acquires on a uniformizer
the product of signs
\[
 (-1)^{e-1}(-1)^{e(d-1)}=(-1)^{de-1}
\]
by Proposition~\ref{prop:tamelabel}, since the second norm
multiplies valuations by \(e\). Thus \(J\) to \(C\) and
then an odd unramified step give the same signed mark as
the direct even step. The upper quartic label uses the
unsigned norm by Lemma~\ref{calc:255vs}, and the lower
relative parameter uses actual restriction. This identifies
the lifts for the whole ball over \(J\), without needing
the new companion assertion over \(C\).
For Lemma~\ref{calc:255wa} over \(J\) we have
\(i+\lfloor b\rfloor\le\lfloor u/2\rfloor\).
The two possible extensions at the fixed line have
isomorphic tensors with \(T_J^\vee\), since \(T_J\kappa=T_J\).
By \eqref{calc:253c} the tensor is induced from the odd
quartic of slope \(D=i+b>i\), so it has single slope
\((D+i)/2=(2m+u)/8\) in these scaled letters.
The denominator eight and the odd Swan give wild
irreducibility as in step~(2) of Proposition~\ref{calc:255vo}. Thus the comparison is signed throughout \eqref{eq:calculation-249} over \(J\), since it is already absolute at \(T_J\) and its tame translates.

Now \(Q\) need not itself satisfy \eqref{eq:calculation-249}. By Proposition~\ref{calcs:F2.21} the three lines over \(C\) for \(Q\) are obtained from those for \(T\) by changes of heights \(\le b\). Their matching is unique since distinct old lines have quotient of height \(i>b\), so the involution over \(J\) fixes the line matching the original fixed line. The corresponding line in \(\operatorname{End}(Q_J)\)
is \(W_J\)-stable. A generator intertwines the irreducible
\(Q_C\) with its twist, hence is invertible. Taking determinants
shows that the character \(\kappa_Q\) on this line squares
to one. Its restriction to \(W_C\) is the specified nontrivial
self-twist. By unramified restriction
\(\Sw_J(\kappa_Q\kappa)\le\lfloor b\rfloor\).
We need just one induction \(A\) from the field of
\(\kappa_Q\) satisfying \eqref{eq:calculation-249}.
For \(\kappa_Q=\kappa\) take \(T_J\), and for a nontrivial
unramified difference take \eqref{calc:306a}. For a positive
difference height \(l\) use \eqref{calc:306l} with
\(r_0=i,\ h=i+l<2i\) and its reference character.
Each of these tests is minimizing.

The arithmetic answer constructed from \(Q\) gives this same
individual value at \(A\) over \(J\). Indeed its selected
extension there agrees on the field of \(\kappa_Q\) with
the fixed-pair answer, even if the two-choice test in
Proposition~\ref{calcs:F2.17} selects a twist. Thus it matches
every induction from that field. Proposition~\ref{calc:255vv}
gives the same lifted compact class. The only possible difference in Proposition~\ref{calcs:F2.21}
was the unramified quadratic. Its restriction \(\zeta_J\)
is nontrivial because \(J/F\) is totally ramified. For
\(X=Y_J\otimes A^\vee\) the slope calculation in Step~3
of Lemma~\ref{calc:255wa} gives positive slope throughout,
rank eight and Swan \(2m+u\). Thus the unramified twist law
gives \(w_J(X\zeta_J)/w_J(X)=(-1)^{2m+u}=-1\), contradicting
the equality at \(A\). This proves equality of the answers. Bijection and the scalar-translate assertion of Proposition~\ref{calcs:F2.17} finish the proof. In particular the argument needs polynomial descent only on the smaller ball \eqref{eq:calculation-249}, without any assertion of regularity on a locus defined by prescribed self-twists.

\proofstep{1}{Order of restriction and companion descent}\hypertarget{proofstep:6695181}{}  At an induced mark the assertion of Proposition~\ref{calc:255vb} over \(PF_2\) is equality on restriction to this field. Only after Proposition~\ref{calc:255wc} may one infer agreement at the new companion over \(F_2\). At residue size two, the odd unramified lifts in
Proposition~\ref{calcs:F1.27} are independent of the presentation
by Lemma~\ref{lem:marked-presentation-descent}(1) at the common
ground mark. This uses neither the bounded correspondence nor
a comparison of companion factors over \(F_2\).
In degree two Lemma~\ref{calc:255vs} uses the compact norm
comparison alone, before Proposition~\ref{calcs:F2.26}.
This order avoids taking the companion assertion as input to itself.

There are two distinct sign tests. Here the ambiguity is the
unramified quadratic over \(F\), still nontrivial on the
totally ramified cubic \(J\), and the test is \(A\) over \(J\).
For the induced pair below the ambiguity is the ramified
character \(\kappa\) over \(F\). Its test must distinguish
the two ground extensions. In both uses of
Lemma~\ref{calcs:F2.24} the origin is normalized before passing
from the even residue degrees back to the ground.
\end{proof}

\subsection{The companion and Frobenius conjugation}

\begin{proposition}[Preservation of the companion under unramified restriction]\label{calcs:F2.26}\label{calc:255wc}
For every fixed induced pair of the nonsplit constructions Proposition~\ref{calc:255ut}, Proposition~\ref{calc:255vd}, the restriction to the unramified quadratic is the full fixed-pair answer at the lifted mark, including its new companion. This applies with \(m>4e_F\) on both sides of \(u=m\). In particular in Proposition~\ref{calc:255vt} the two-choice test over a nonnormal cubic always selects the fixed-pair answer itself, with no quadratic correction.
\end{proposition}
\begin{proof}
Let \(P\) be the original field, \(\kappa\) its character and \(F_2/F\) unramified quadratic. Over \(F_2\) use the lifted pair beginning at \(P F_2\). The restriction of \(Y\) and the fixed-pair answer there agree on \(P F_2\), by Proposition~\ref{calc:255ur}, Proposition~\ref{calc:255vb}. The common restriction to \(P F_2\) is irreducible.
After removing the inducing line its slope has denominator
four, unchanged by unramified restriction, so Swan integrality
forces every constituent to have dimension divisible by four.
The intertwining space there is therefore a line. Its action
by \(W_{F_2}\) factors through \(\Gal(P F_2/F_2)\), so
exactly one of \(Y,Y\kappa\) restricts to the fixed-pair
answer on \(F_2\). Write \(Y_*\) for this choice. At the ground mark \(T\), both choices have the right factor, also at all tame translates.

Take \(L=m-2i\) and \(R=u/2\). Since \(L<R\), the
whole ball \(S(T,A)\le m+L\) is minimizing. Put \(K=F_2\)
and write \(\zeta_K\) for its nontrivial unramified quadratic
character. Over \(K\) the two old fields become one, since
the ground unramified quadratic restricts trivially. The
fields of the new pair have characters
\(\kappa|_{W_K}\) and \(\kappa|_{W_K}\zeta_K\).
The ball over \(K\) is covered by inductions from precisely
these two families by Step~3 of Proposition~\ref{calcs:F1.20},
or Proposition~\ref{calcs:F3.11} with \(h=L,\ j=0\).
Only the rank-two count in that proposition is used.
In particular it covers \(L\ge(m+1)/2\), when the
ordinary polynomial can move. The two fields here are
those of the pair over \(K\); the first-field identities
and the companion identities there hold for the selected
\(Y_*|_{W_K}\) by the fixed-pair construction over \(K\).

For arbitrarily large odd primes \(n\), restrict next from
\(K\) to \(F_{2n}\). The two fields remain distinct and the
restriction of \(\zeta_K\) is the new unramified quadratic
because \(n\) is odd. By Lemma~\ref{calc:255ve} the restrictions
of \(Y_*\) match the compact lifts on these two fields, which
again cover the whole ball. The lift used in this tower is
the one of Lemma~\ref{calc:255wa}. The quartic norm is
transitive. On each quadratic test the composed valuation
sign is \((-1)^{n-1}(-1)^n=(-1)^{2n-1}\) by
Proposition~\ref{prop:tamelabel}. Below \(m\) the relative
parameter is actually restricted. This only uses the
fixed-mark lift and Proposition~\ref{calc:255vv}.

On the ground, \(Y_*T^\vee\simeq YT^\vee\) since
\(T\kappa=T\). This tensor has slope \((2m+u)/8\) by
\eqref{calc:253c} and \(D>L\ge i\), and is wild-irreducible
by the denominator-eight and odd-Swan argument of
Proposition~\ref{calc:255vo}. Apply Lemma~\ref{calc:255wa}
with \(p=L\) to the quotients by the value at \(T\).
The value at \(T\) itself is correct for either choice.
This gives absolute signed agreement for \(Y_*\) throughout
the ground ball.

The original companion of \eqref{calc:306a} lies in this ground ball and distinguishes the two choices. Indeed let \(T'=\Ind_{P'/F}\chi'\) be the test in that
formula. On \(P'\) the character \(\kappa\) becomes the
nontrivial unramified quadratic. For \(Z'=Y_{P'}/\chi'\), induction gives
\(\Sw_{P'} Z'=2m+u-4i=2L+u\), an odd number.
There are no inertia invariants. Otherwise Frobenius on
the invariant subspace would supply a line and hence a
nonzero map from a two-dimensional induction to the
irreducible \(Y\). Thus the Artin conductor differs from
this Swan by four, and the additive normalization contributes
a multiple of four to the twist exponent. The induction
constant is identical for the two choices.
Thus
\[
 \frac{w_F((Y\kappa)(T')^\vee)}
      {w_F(Y(T')^\vee)}=(-1)^{2L+u}=-1 .
\]
Both \(Y_*\) and the original fixed-pair answer \(Y\) have the
prescribed individual value at \(T'\), forcing \(Y_*=Y\). This argument does not try to distinguish two ground signs by restricting the original companion test, which becomes a first-field test. Iteration gives the result at all successive unramified quadratic steps. The assertion over the nonnormal cubic follows by applying the result to its first projective field: upon unramified restriction the ordinary fixed-pair answer is precisely the canonical triple answer of Proposition~\ref{calc:255vr}.
\end{proof}

\begin{proposition}[Common maps at the projective break]\label{calcs:F2.27}\label{calc:255wd}
Let \(m>4e_F\), \(u>2m/3\), and take an induced minimizing mark of least break \(i=m/3\). Put \(b=(u-2i)/4\). The projective group need not be Klein four over the ground. The fixed-pair answer has the following properties.

\noindent\(\bullet\)\enspace It is identical in both directions at every induced minimizing mark with a field whose character, on the unramified quadratic, differs from a projective inducing character of the original mark there by a quadratic character of height \(\le b\). In particular all individual inductions from each such ground field have their signed comparisons, at arbitrary conductors.

\noindent\(\bullet\)\enspace This includes the entire ball \(S(T,Q)\le m+i+\lfloor b\rfloor\).

\noindent\(\bullet\)\enspace At every minimizing test the individual square is correct. This last assertion also holds for all primitive minimizing marks in Proposition~\ref{calc:255vt}, including nonnormal cubics, with the same nonsplit inequality on \(u\).
\end{proposition}
\begin{proof}
Indeed write \(T=\Ind_P\chi\) and \(s\) for the involution. We have \(h(\chi)=2i\) and \(v_P2\ge i\). Thus \(\chi^2\) kills \(U_P^{i+1}\) by squaring increments. Write \(\rho=\chi/\chi^s\). Then \(\rho^2\) is trivial on
units since \(s\) gains \(i\) on principal units and fixes
the residue lifts. Since \(\rho\) is trivial on ground scalars,
\(\rho^2(\pi_P)^2=1\). The norm from \(PF_2/P\) has even
valuation and surjects on every unit group. Thus over the
unramified quadratic \(F_2\) the inducing ratio has order
exactly two and still has height \(i\). The projective group is then Klein four: the diagonal quotient has order two and the interchanging element squares to a scalar. Its three inducing characters have break \(i\); the other two restrict on \(PF_2\) to the inducing ratio, impossible at a strictly larger or smaller break by quadratic Herbrand restriction.

By Proposition~\ref{calc:255wc} the true answer there is the canonical triple answer. By Proposition~\ref{calc:255vu} and the ball count of Proposition~\ref{calc:255vx}, after further large odd prime residue extension it has signed agreement throughout the indicated ball. Thus Lemma~\ref{calc:255wa} proves that agreement over \(F\), with absolute and tame normalization provided by the original field. The ball count over \(F\) itself is the truncated \eqref{calc:306l} count with \(j=\lfloor b\rfloor<i\), as in Proposition~\ref{calcs:F2.21}. In particular there is an induction in this ball from each ground field differing from the original by a quadratic change of height \(\le b\), and the ordinary count exhausts the ball.

If the original triple exists already over \(F\), Proposition~\ref{calcs:F2.18} applies to any of its three lines. Otherwise the two new lines over \(F_2\) are exchanged by Frobenius. Indeed an invariant intertwining line would yield another quadratic self-twist over \(F\), by the determinant argument of Corollary~\ref{calc:255wb}. A ground character cannot be within height \(b\) of either exchanged line since their quotient has height \(i\). Thus the only possible close ground fields in this case differ from the original by height \(\le b\). They have break \(i\) and give least-break presentations: a smaller self-twist cannot interchange inducing lines whose ratio has height \(i\), or fix them individually by nontrivial restriction. For each such pair compare the two outputs on \(F_2\); they are identical by Proposition~\ref{calcs:F2.26}, Proposition~\ref{calcs:F2.18}. Hence they differ at most by the unramified quadratic, by wild irreducibility. One induction in the smaller ball from the new field distinguishes this sign as in Corollary~\ref{calcs:F2.25}. This proves the two-sided independence and the full assertion on inductions.

Finally apply the square of the quotient calculation Lemma~\ref{calcs:F2.24} to the full minimizing ball. Over \(F_2\) and its large odd prime residue extensions the comparison has individual squares by Proposition~\ref{calc:255vw}. For a nonnormal primitive mark use Proposition~\ref{calcs:F2.17} over \(F_2\), where the cubic is cyclic; the same compatibility in the odd residue towers follows on the triple by Lemma~\ref{calc:255ve} and by uniqueness of cyclic descent at fixed determinant. In the cyclic primitive case Proposition~\ref{calcs:F2.20} already suffices. The trace calculation descends the squared quotient, with the possible odd degree removed exactly as there (also by the already known fourth powers). Absolute and tame values at the origin are correct by Proposition~\ref{calcs:F2.17} or the fixed pair. This proves the square assertion without determining the individual signs at the other minima.
\end{proof}

\begin{proposition}[Individual factors for Frobenius-exchanged tests]\label{calcs:F2.28}\label{calc:255we}
Let \(P/F\) be a fixed induced marking field of the nonsplit problem, and write \(\kappa=\kappa_P,\ F_2/F\) unramified quadratic, \(s\) its involution. Take the matched lifts of Proposition~\ref{calc:255wc}. Then there is individual signed agreement over \(F_2\) at every line or irreducible quadratic \(A\) such that
\begin{equation}\label{eq:calculation-250}
\fitmath{.86\linewidth}{A^s\simeq A\kappa_{F_2}.}
\end{equation}
Here \(\kappa_{F_2}\) denotes restriction. This includes tests not fixed by \(s\). The result uses a degree-four induction of the test on the Weil side, without using a general arithmetic rank-four pair formula.
\end{proposition}
\begin{proof}
For a line the ground induction is irreducible and fixed by \(\kappa\), hence induced from \(P\). We apply the individual comparison and the unramified induction identity in Proposition~\ref{calc:255vw}. If a quadratic \(A\) is fixed by \(s\), it is itself a quadratic induction from \(PF_2\) by \eqref{eq:calculation-250}, so Proposition~\ref{calcs:F2.26} applies. Otherwise \(\Ind_{F_2/F}A\) is irreducible and fixed by \(\kappa\). The two eigenspaces of the self-intertwiner give
\begin{equation*}
\fitmath{.987\linewidth}{\Ind_{F_2/F} A=\Ind_{P/F} B,\qquad
       \dim B=2,\qquad S=B/\chi ,}
\end{equation*}
with \(B\) irreducible, where \(T=\Ind_{P/F}\chi\). Put \(h=\operatorname{depth} S\). Then \(h\ne D=(R+L)/2\), a strict odd quarter. Induction gives
\(J_{Y_{F_2}}(A)=w_P(Z S^\vee),\qquad Z=Y_P/\chi .\)
Both induction constants disappear by the ranks. Also \(2 S(T_{F_2},A)\), with \(S(\ ,\ )\) denoting pair Swan, equals \(4i\) plus the Swan of \((1+\eta^{-1})S^\vee\) on \(P\), where \(\eta=\chi/\chi^\sigma\). Thus for \(h>L\) the pair distance is \(2h-L\) and otherwise it is \(\le L\). In particular \(h<D\) is exactly the minimizing case.

We check the specialization in detail since treating \eqref{eq:calculation-250} as an ordinary descent of a pair of equal signs would not suffice.

\proofstep{1}{Normalizing the arithmetic and compact references}\hypertarget{proofstep:6708026}{}  We use the arithmetic expressions \eqref{eq:calculation-178}, \eqref{eq:calculation-179} with \(c=2\) and determinant discrepancy one, with the convention of Proposition~\ref{calc:255va}. On the compact side use one individual expression over \(F_2\). For \(h>D\) divide by
\(w_{F_2}(T_{F_2} A^\vee)^2=w_P((1+\eta^{-1})S^\vee)^2.\)
The equality is by the two inductions, with the squares removing their constants. For \(h<D\) divide the arithmetic root by \(w_P(Z)^2\) and the compact one by \(J_{\Pi_{F_2}}(T_{F_2})\). The latter is minus \(w_P(Z)^2\) by odd marked Swan, Proposition~\ref{calc:255ur}, Proposition~\ref{calc:255vb}. Thus the two normalized expressions must be opposite in this case.

We use the split sources of Lemma~\ref{calc:255ul} or Lemma~\ref{calc:255uv}, over the original field after the odd tame scaling there, and their true unramified lifts to the quadratic residue extension. The two-induction equality is exact for their sum by rank two. In the lower normalization the sign is again minus: the two ground marked Swans \(m+S_1,m+S_2\) sum to \(2m+u\) odd. In the higher normalization the reference is unchanged. All these statements persist in the auxiliary odd towers: the two quadratic inductions commute with such restriction by Mackey. If a test splits one uses the constituent expressions, with the strict gap on the same side for both. In particular one can use the two relatively prime towers of Proposition~\ref{calcs:F1.15}.

\proofstep{2}{Compact action over the residue extension}\hypertarget{proofstep:6709527}{}  In the lower row use \eqref{eq:calculation-180} or \eqref{eq:calculation-181}, or its unequal version, at \(A\) over \(F_2\), with just one test. In \eqref{eq:calculation-180} the relative argument \(1-X/g\) is principal, so the signed unramified lift of the relative odd label gives exactly the initial label at its norm. The normalized test change uses the lifted mark. In \eqref{eq:calculation-181} the same assertion applies to \(1-g/X\), and the central argument is separately normed. There is only the latter argument at unequal depths. For the split sources the changes of quadratic labels on lifting are the norm lifts since the two quadratic valuation signs cancel in each change. The normalized identities are therefore the split formulas used in Proposition~\ref{calcs:F1.15} with the second arguments replaced by these norms.

In the upper row take \eqref{eq:calculation-210} or \eqref{eq:calculation-211} for one test over \(F_2\), with the embedded quartic coefficient. The action in the denominator is that of the initial quartic label on the product of the polynomial argument and its conjugate. The same statement holds for the product of the two split labels. In \eqref{eq:calculation-210} the ratios are principal by the increasing displacement margins. In \eqref{eq:calculation-211} the two unramified signs on the split source labels cancel: the two test polynomial evaluations have the same valuation, by unequal depths or by the common nonmaximal displacement strictly below both split displacements. The recursive mark label is squared. The normalized test at \(A\) can be chosen over \(F_2\) by \eqref{eq:calculation-196} or the intersection prescription of Lemma~\ref{calc:255aw}. The angular cancellations in Proposition~\ref{calcs:F1.26} are over this very field. The unramified norm of a polynomial here is its product with the coefficient conjugate, including on the split algebra. Hence no singular variable or new source label has been introduced. All testing labels remain the genuine ones over \(F_2\).

\proofstep{3}{Specializing the normalized principal arguments}\hypertarget{proofstep:6711634}{}  In the high case multiply through by the relative determinant at \(N_{P/F}a_C\) as in Proposition~\ref{calcs:F1.15}, Proposition~\ref{calcs:F1.26}, using the ground determinant and the normed compact arguments just described. Cancel the first principal argument over \(P\) by low linear factors at the original mark and its four adjusting pairs. The divided identity \eqref{eq:calculation-182} removes the change from the two split monics, with the same residue at infinity in the high case: its only new test there is precisely the rank-two \(S\). The varying split labels now occur only in a single second argument, the product of the auxiliary arguments and the norm from \(F_2\), including the fixed determinant divisor. Independent changes of the two labels therefore force it to the ordinary range in the proof after \eqref{eq:calculation-182}, respectively to the prescribed range of \eqref{eq:calculation-202}. Its coordinates are regular through zero: the new factors are products of the two coefficient conjugates of the individual rational expressions, whose denominators have the fixed leading terms of Proposition~\ref{calcs:F1.15} or Proposition~\ref{calcs:F1.26}. The same holds for the two evaluations of fixed test labels, by taking principal variations over the residue extension. Thus one applies the ordinary trace there or the full recursive law \eqref{eq:calculation-88}, followed by the trace specialization of Proposition~\ref{calc:255um}. Use odd unramified degrees \(d\) and write \(k\) for the residue
field at the chosen tame stage. Then \(k_2\otimes_k k_d=k_{2d}\), and the involution acts on the
first factor alone. Thus the conjugate arguments and the trace
of each coefficient use fixed ground operations, as in Step~4
of the proof of Lemma~\ref{calc:255wa}. The deformation
coordinates belong to the ground factor. In the low case retain
the fixed minus sign on the split locus. It remains \((-1)^d=-1\)
in every chosen degree, so specialization at zero carries that
same sign. The powers at fixed factors and their descent are as in Proposition~\ref{calcs:F1.15}, with the unramified quadratic commuting with the tame scalings. Undoing the low factors proves equality of the normalized expressions above \(D\) and their opposition below \(D\). Restoring the stated references proves \eqref{eq:calculation-250}'s individual comparison.

\proofstep{4}{Sign and rank at specialization}\hypertarget{proofstep:6713789}{}  The specialization input is the identity for quadratic split sources in Proposition~\ref{calcs:F1.15}, Proposition~\ref{calcs:F1.26}. For \(A^s\not\simeq A\), put \(I=\Ind_{F_2/F}A\) and use its presentation \(\Ind_{P/F}B\). The two inertia-index corrections are
\begin{equation*}
\fitmath{.987\linewidth}{2\Sw_{F_2}(T_{F_2}A^\vee)
       =4i+\Sw_P((1+\eta^{-1})S^\vee),\qquad
       2\Sw_{F_2}(Y_{F_2}A^\vee)
       =8i+\Sw_P(ZS^\vee).}
\end{equation*}
In particular the second Swan over \(F_2\) is \(4i+4\max(D,h)\), equal to \(2m+u\) just for \(h<D\). The induction constants have exponents eight at \(Y\), and four at \(T\). They disappear by \(\lambda^2=\det(\Ind1)(-1)\). For a split source use each quadratic separately and multiply. Thus before normalization the two evaluations for the split sources are equal. Below \(D\), division by the square of the ground marked value on \(P\) on one side and by the lifted mark on the other introduces exactly \((-1)^{2m+u}=-1\), also on the split sources. Above \(D\) the squared reference contributes no sign. In particular neither normalized comparison is obtained by squaring an unknown answer at \(A\).

More explicitly the quartic-label arguments replacing those of Proposition~\ref{calcs:F1.26} after norm are \(g_A g_A^s/g^2\) below \(D\) and \(g_A g_A^s/(N_{P/F}a_C)\) above \(D\) after determinant removal. Their polynomial degrees count two quadratic tests. The additive trace of the single numerator over \(F_2\) is the sum of the two conjugate traces, also giving \(c=2\) on \(P\). The test character over \(F_2\) is retained once. On the relative quadratic field use instead the product of the two conjugates of the principal factor of \eqref{eq:calculation-180} or \eqref{eq:calculation-181}. These substitutions preserve the precise inputs to the interpolation. The arithmetic side is the one quadratic \(S\) over \(P\), so the divided identity eliminating the first monic error has the same degree and slope bounds. The second argument is a product of two factors with the same positive margins and unit denominators, and the two independently variable split labels evaluate on it after norm. All test terms on the fixed unramified quadratic descend as trace phases by applying trace to the coefficients, over odd residue degrees. Hence the same label variations force the ordinary or recursive restriction on that product, and the specialization retains the indicated constant minus sign. This verification uses the split-source formulas and their regularity, without an arithmetic-to-compact correspondence for \(I\).

\end{proof}

\subsection{Scalar and quadratic factors and the norm obstruction}

\begin{corollary}[All scalar and quadratic squares at the projective break]\label{calcs:F2.29}\label{calc:255wf}
For every marking of Proposition~\ref{calc:255wd}, induced or primitive, the individual comparison holds in square at every scalar and rank-two test, at any conductor. For induced marks a stronger signed identity over the quadratic residue extension is the reason for the result.
\end{corollary}
\begin{proof}
Only the case of an induced mark not already giving a split triple and the nonnormal primitive case need proof, by Proposition~\ref{calc:255vw}. For the first case use the triple of Proposition~\ref{calcs:F2.27} on \(F_2\). Write its lines as \(\kappa_1=\kappa_{F_2},\kappa_2,\kappa_3\); the last two are exchanged by the residue involution, with product \(\kappa_1\). For any ground line or wild-irreducible quadratic \(Q\),
\(A=Q_{F_2}\kappa_2\)
satisfies \eqref{eq:calculation-250}, since
\(A^s=Q_{F_2}\kappa_3=A\kappa_1\). If \(A^s\simeq A\),
then \(A\) has the nontrivial self-twist \(\kappa_1\)
and is induced from \(PF_2\). Otherwise use the exchanged
case of Proposition~\ref{calcs:F2.28}. In both cases
the discrepancy is one. By Proposition~\ref{calc:255wc}, Proposition~\ref{calc:255vr} the fixed-pair answer on \(F_2\) is also the answer for the second line. Its paired identity at \(\kappa_2\) proves individual agreement at \(Q_{F_2}\) itself. The unramified power rule checked in Proposition~\ref{calcs:F2.20} now gives the square on the ground, with matching unramified signs. If \(Q\) is induced from the unramified quadratic use the unramified induction rule of Proposition~\ref{calcs:F2.20} and the scalar squares on \(F_2\) directly. This covers the remaining irreducible quadratic cores and all their scalar shifts. A sum of lines uses the two line results.

In the nonnormal primitive case pass to its cubic \(J\). The arithmetic and compact restrictions there are matched at the fixed pair by Proposition~\ref{calcs:F2.26}. Thus the result just proved applies on \(J\). The ground discrepancy already has fourth power one by Proposition~\ref{calcs:F2.20}. Its cube is the discrepancy over \(J\): for the minimum this is \eqref{eq:calculation-238}. For scalars and wild-irreducible quadratic tests off the minimum use the same power calculation as Proposition~\ref{calcs:F2.20}, now with the nonnormal permutation determinant. The arithmetic extra sign is one by even Swan and even rank. In the upper compact formula the extra testing sign is absent on the principal argument and the mark label is squared. For the scalar use \eqref{calc:257b} with unsigned quartic action and fourth power of the scalar standard when present. In the lower formula the relative label acts on a principal unit and the central action is the norm lift; the reference square kills the sign. For unequal depths in the lower row use \eqref{calc:258a}, \eqref{calc:275a}, with the changed quadratic label quotient norm lifted and the two rank-two products of identical Swan parity. These are precisely the sign checks of Proposition~\ref{calc:255vt} with the arbitrary nonminimizing test. Hence the sixth power is one, yielding the square. Unramified inductions already have their squares by Proposition~\ref{calcs:F2.20}. The statements extend to the marked translates by Proposition~\ref{calc:255vy}.
\end{proof}

\begin{lemma}[The quadratic discrepancy on the larger-break field]\label{calcs:F2.30}\label{calc:255wg}
We apply Proposition~\ref{calc:255vf} with \(i_1\ge i_2\). The answer from the second pair gives correct individual squares at every induction from the first field and its companion, at every conductor. When \eqref{eq:calculation-227} holds, the quotient on the aligned odd type of Lemma~\ref{calc:255vj} is quadratic on the entire field. In particular this holds even if \(j>D/2\). This direction of comparison matters.
\end{lemma}
\begin{proof}
For \(u<m\) use Lemma~\ref{calc:255vg}, Lemma~\ref{calc:255vh}. For \(m\le u<2m\) use \(P=P_1,\ L=m-2i_1,\ D=L+b\) and \(j\) the break of \(P_1P_2/P_1\). First take \(j<L\), so \eqref{eq:calculation-227}
holds by the conjugate-ratio argument of
Proposition~\ref{calcs:F2.5}. Compare the two answers at the common compact input, and let \(d(A)\) be the second arithmetic root divided by the first at a first-field test \(A\). By the paired identity of the second construction, and the individual identities of the first at both tests,
\begin{equation}\label{eq:calculation-251}
\fitmath{.86\linewidth}{d(A)d(A\kappa_2)=1 .}
\end{equation}
This also holds for a split induction by the scalar pairs. On the odd quartic over \(P\), put \(\zeta\) for the label quotient of Lemma~\ref{calcs:F2.6}. The change of the testing line is by the restriction of \(\kappa_2\), of height \(j\). For a low change from \(\chi_1\) with ordinary coefficient \(z\) of height \(h<D\), take the common lattice of grades \(>D/2\), and let \(c\) be the coefficient of that additional line there, of order at least \(-j\). In \eqref{eq:calculation-178} and its absolute normalization the quotient uses only the evaluation of \(\zeta\) on \(s_P(G-z)\), with the raw scale \(s_P\). Changing \(z\) to \(z+c\) changes the argument by relative order at least \(D-j>b\). Thus the two ratios in \eqref{eq:calculation-251} are equal, by Lemma~\ref{calcs:F2.6}, not just reciprocal. For \(h>D\) the principal argument is \(1-G/z\) by \eqref{eq:calculation-179}, with equal determinants. The additional order is at least \(2h-D-j>b\), using the common lattice above \(h/2\). This proves the squares on all first-field inductions. The same proof works on the companion, whose relative break \(j\) is unchanged. The argument for an unramified overlap within the same pair is unnecessary.

If \(j=L\) then \(i_1=i_2=m/3\), since \(j\le i_2\le i_1\le L\). The squares follow from Corollary~\ref{calc:255wf} at the second mark, including the collision where
\eqref{eq:calculation-227} need not hold.

When the monic is aligned, the marked value and the tests of
integral heights \(L\le h\le R\) already detect the whole
square of the label quotient over \(P\). Indeed put
\(N=4D=-v_K(G)\), which is odd, and \(\rho=\zeta^2\).
By \eqref{eq:calculation-232}, \(\rho\) kills \(P^\times\)
and all grades above \(4b\). The marked square gives
\(\rho(s_PG)=1\). Divide the low squares by the marked
square and use the high squares directly. By
\eqref{eq:calculation-178} and \eqref{eq:calculation-179},
respectively, we get
\[
 \rho(1-z/G)=1\quad(h<D),\qquad
 \rho(1-G/z)=1\quad(h>D),\qquad v_Pz=-h .
\]
Every leading digit of \(z\) occurs, since the law
\(1+x\mapsto\psi_P^\circ(zx)\) on
\(U_P^{\lfloor h/2\rfloor+1}\) extends to a character of
\(P^\times\).

For each odd \(t\) with \(1\le t\le 4b\), precisely one of
\((N-t)/4,(N+t)/4\) is an integer. Take that height.
It lies in \([D-b,D+b]=[L,R]\), and the corresponding
increment above has \(K\)-order \(t\). Its leading digit
runs over all nonzero residues since \(K/P\) is totally
ramified. Repeated squaring gives all leading digits at the
even grades as well, since \(4b<4i_1\le v_K(2)\) and
residue squaring is bijective. Successive cancellation thus
gives \(\rho|_{U_K^1}=1\). The ground units supply the
residue group, and \(v_K(P^\times)=4\mathbf Z\) together
with \(v_K(G)=-N\) generates \(\mathbf Z\).
Hence \(\zeta^2=1\) on \(K^\times\).

\proofstep{1}{Choosing a mark of least inducing break}\hypertarget{proofstep:6723094}{}  If there is an induced minimizing mark, take one whose least inducing break is smallest among the ground induced minimizing marks. Then its fixed-pair bijection has the individual squares at every minimizing test, and at all inductions from the least-break fields of all induced minimizing marks, including all their nonminimizing translates. Indeed apply the preceding result with each such testing field first. For a primitive minimizing test pass to its tame cubic. The original mark has an inducing presentation of the scaled break, still least: its ratio of height \(L\ge i\) excludes any lower self-twist by restriction. The new test has a projective presentation of break \(m/3\) in the scaled letters. Thus the same conclusion holds there with this testing field first, using Proposition~\ref{calc:255vl} for the lift. The sixth and fourth powers on the ground from the cubic rule and Proposition~\ref{calcs:F2.8} give the square. If there is no induced mark use Corollary~\ref{calcs:F2.29}. For a bijection with the chosen power properties one fixes the same minimum-break pair on each common minimizing locus, which is intrinsic by \eqref{calc:248a}, \eqref{calc:249a}. This is not independence of the choice among such pairs.

Finally, where \eqref{eq:calculation-236} identifies the recursive coefficients already, the comparison between the two compact inverses at common \(Y\) has identical squares at every test: use the preceding first-field and companion squares with Proposition~\ref{calc:255vd} on the squared label quotient. The analogous lower conclusion is Lemma~\ref{calcs:F2.4}. In the moving-coefficient case this last transfer cannot be inferred just by squaring the coordinate errors in Proposition~\ref{calcs:F2.7}.
\end{proof}

\begin{lemma}[The norm obstruction between minimizing fields]\label{calcs:F2.31}
Let \(T=\Ind_{P_1/F}\chi_1\) have odd Swan \(m\) in a least-break presentation. Consider another candidate field \(P_2\) with \(i_2\le m/3\), and assume the compositum \(B\) is totally ramified biquadratic. We use \(i_1,i_2,i_3,j_1,j_2\) of Proposition~\ref{calc:255vf}, \(L_1=m-2i_1\), and write \(c=i_1+i_2-i_3\). Suppose \(j_1<L_1\). Then the least pair Swan between \(T\) and an induction from \(P_2\), with dual on the second test, is
\(2m-c .\)
In particular \(P_2\) supports a minimizing test for the quartic marked by \(T\) exactly when \(c>\delta/2\). At such a field all its minimizing lines are one fixed line times the characters of height \(<D_2\), where \(2D_2=m+R-2i_2\). This gives the distinct-break assertion below and the positive weak-break fields of \eqref{calc:306l} from the same calculation.
\end{lemma}
\begin{proof}
Indeed for \(\sigma\) over \(P_2\) the conjugate ratio of \(\chi_{1,B}\) has height \(l=2L_1-j_1\) by strict Herbrand restriction. Put \(H=l+j_2\). A norm-one element of \(U_B^{H+1}\) can be written \(x/\sigma x\) with \(x\in U_B^{l+1}\) by the two-term uniformizer argument of \eqref{calc:306l}. Thus the line on \(U_B^{H+1}\) factors through the norm and extends on \(P_2^\times\). On \(U_B^H\) a detecting \(x\) on grade \(l\) proves impossibility. Every change of the extended line by \(\alpha\) gives exact difference height \(\max(H,\Sw\alpha_B)\), including the endpoint. Induction from \(B\) adds \(i_1+i_2+i_3\), giving \(2m-c\). In the minimizing range \(\Sw\chi_{1,B}=2(m-i_1)-j_1=H+c>H\). The extension therefore has height \(m-i_2\); the inequality on \(\alpha\) is precisely \(2\Sw\alpha-j_2<m+R-i_1-i_2-i_3\) above \(j_2\), and automatic below or at \(j_2\). Every allowed change is strictly shallower than \(m-i_2\), so the induction has odd Swan \(m\) and is irreducible. The conjugate ratio of the line over \(P_2\) has height \(m-2i_2\), by its odd leading grade after displacement, excluding a self-twist of smaller break. In particular \(j_2=2i_1-c<2b_1\). If \(i_1\ge i_2\), then \(j_1\le j_2\), as required in Proposition~\ref{calc:255vi}. The equality case \(j_1=L_1\) is deliberately excluded: the conjugate ratio can lose its last grade on restriction. For a companion with unramified compositum use \eqref{calc:306a}.
\end{proof}

\begin{proposition}[A common recursive coefficient across induced marks]\label{calcs:F2.32}\label{calc:255wh}
For a fixed arithmetic \(Y\) with \(m\le u<2m,\ 2L_a<u\) at the given marks and \(m>4e_F\), all the compact inverses at induced least-break marks have the same recursive character in the common normalized presentation. They can be taken at one actual quartic coefficient, and the quotient of any two full field labels there has square one. Consequently their scalar and quadratic profiles have identical squares everywhere. This removes the moving-coefficient obstruction of Proposition~\ref{calc:255vk} without asserting that fourth-power precision suffices for squaring.
\end{proposition}
\begin{proof}
We need an auxiliary field whose break is close to \(\delta/2\), which need not be a possible break at the original scale.

\proofstep{1}{Different least breaks}\hypertarget{proofstep:6728212}{}  For minimizing induced fields of breaks \(i>k\), necessarily \(k>\delta/2\). Conversely, given the first mark of break \(i\), any quadratic field of break \(k\) with
\(\delta/2<k<i\)
supports a minimizing induction of least break \(k\).

Indeed \(i_3=i,\ j_1=k,\ j_2=2i-k\), hence \(c=k\) in the preceding proof. The obstruction is \(2m-2i-2k\), and induction adds \(2i+k\).

\proofstep{2}{Sharper vanishing of the label quotient}\hypertarget{proofstep:6728630}{}  In Proposition~\ref{calc:255vi}, Lemma~\ref{calc:255vj} put \(i=i_1>k=i_2\), so \(j=k\), and \(b=i-\delta/4>\delta/4\). In the first-field odd algebra the label quotient actually kills all grades
\begin{equation}\label{eq:calculation-252}
\fitmath{.86\linewidth}{>4k-\delta .}
\end{equation}
Indeed let \(t\) be its last principal order in \(P\)-units. The proof of Lemma~\ref{calcs:F2.6} after \eqref{eq:calculation-233} only needs \(t>j/2,\ j-t<q_0\) in order to exclude that last grade. Here \(q_0=\delta/4\), and both inequalities hold for \(t>k-\delta/4\). More explicitly the weighted-norm proof at \(j<D/2\) removes the square through \(t\) by \(2t-j+q_0>t\). At \(j>D/2\) the trace perturbation there has \(w=t-j/2-O(1)>0\) in scaled orders, the norm term is a square through \(t\) by \(2w+q_0>t\), and \(w+D-j>t\) by \(D>3j/2\). All gaps increase after scaling. Even last grades are already excluded by Lemma~\ref{calc:255wg}. This proves \eqref{eq:calculation-252}, including on the first companion.

\proofstep{3}{Passing to the common coefficient}\hypertarget{proofstep:6729696}{}  Order the original pair by \(i_1\ge i_2\). If \(R/2<L_1\), \eqref{eq:calculation-236} gives both strict
bounds of \eqref{eq:calculation-242}, since \(R/2\) is an odd
quarter and both orders are in \(\tfrac12\mathbf Z\).
For the resulting common coefficient use the separation of
the squared quotient in step~(5) below, with the second
original inverse in place of \(\Pi_0\). At the possible collision \(L_1=i_1,\ 2b_1<i_1\) use the weak-field presentation in Proposition~\ref{calcs:F2.7}. If it differs from the second original presentation, the shared test has a projective triple by its two self-twists, so Proposition~\ref{calc:255vr} identifies its maps. The equality \(R/2=L_1\) is impossible.

Otherwise \(R>2L_1\), hence \(4i_1>m+\delta/2\), and \(3i_1\le m\) implies \(i_1>\delta/2\) and \(\delta<R\). Also \(i_2>\delta/2\) by the different-break calculation if they differ. Pass to a sufficiently large odd Galois tame scaling of Lemma~\ref{calc:255ve}, using scaled letters. Take the smallest positive odd integer \(k>\delta/2\). Then
\(k<\min(i_1,i_2),\qquad 4k-\delta<R .\)
Such a quadratic field exists since \(k<2e\), by the quadratic unit filtration. We use the new minimizing field \(P_0\) just constructed. At the lifted \(Y\), compare each of its two lifted compact inverses with the same compact inverse at \(P_0\). These are the lifts by Lemma~\ref{calcs:F1.30}, Proposition~\ref{calc:255vv}.

We prove the needed signed variation at an entire compact label ball. This stronger assertion is needed for recovery of the coefficients here. The fourth powers in Proposition~\ref{calcs:F2.7} have already been treated directly by the terminal trace, without identifying the two companion constants.

\proofstep{4}{A freely moving trace digit}\hypertarget{proofstep:6731245}{}  Write \(\Pi_0\) for the inverse at \(P_0\), \(L_k=m-2k\). We have \(L_k>R/2\) by \(4k-\delta<R\). For the discrepancy of \(Y,\Pi_0\), on the entire minimizing set, the signed variation under an additional compact label of height
\begin{equation}\label{eq:calculation-253}
\fitmath{.86\linewidth}{s<L_k,\qquad s<a=(m+1)/2}
\end{equation}
is trivial. First take a centre induced from any field of least break \(k\). Changes of distance \(s<L_k\) are inducing changes of that height or less on this same field, by Mackey and the compact count as in Proposition~\ref{calc:255ut}, Lemma~\ref{calc:255vc}. In detail at positive height below \(L_k\) the second Mackey term has height \(L_k\), so the distance is the height of the change. There is no conjugate identification of two such changes, and at fixed determinant on a uniformizer their number through \(s\) is \(2(q-1)q^s\), exhausting the compact label changes. This includes the tame changes. We apply the pair map at this field to \(\Pi_0\). Its output and \(Y\) have aligned odd monics and the quotient kills grades \(>4b_k\) by Proposition~\ref{calcs:F2.5} and
Lemma~\ref{calcs:F2.6}, with \(b_k=k-\delta/4\). Indeed \(k<L_k\) and \(k<2b_k\); for the original pair use its individual agreement. An inducing change through \(s\) moves the low odd argument by order \(\ge4(D_k-s)>4b_k\) in quartic grades. This proves \eqref{eq:calculation-253} at those centres.

More explicitly, fix the auxiliary mark on \(P_0\) and its
inverse \(\Pi_0\) before further residue extension.
Lemma~\ref{calcs:F1.30} lifts this pair with \(Y\) to
every sufficiently large odd prime residue degree.
In each such field let \(A\) be any minimizing centre of
least break \(k\), and choose its inducing field \(P_A\)
there. The same centre minimizes for the lifted \(\Pi_0\)
by the common conductor function. Apply the fixed-pair
map at \(P_A\) to this compact input and call the result
\(Y_A\), suppressing restriction in the other symbols.
For a change \(A'\) in \eqref{eq:calculation-253},
Proposition~\ref{calcs:F1.26} gives
\[
 \frac{J_Y(A')/J_{\Pi_0}(A')}{J_Y(A)/J_{\Pi_0}(A)}
    =\frac{J_Y(A')/J_{Y_A}(A')}{J_Y(A)/J_{Y_A}(A)} .
\]
If \(P_A\) belongs to the original pair, both compact
comparisons are individual. Otherwise the two arithmetic
outputs at \(\Pi_0\) have \(P_A\) first and \(P_0\)
second in Lemma~\ref{calcs:F2.6}. The relative break
satisfies \(j\le k<2b_k\). Thus the right side is one.
The choice of \(P_A,Y_A\) can be made separately at each
point, after the extension has been fixed.

Here is how to reach every centre, without assuming the discrepancy is a character of the compact label. At an ordinary coefficient \(\gamma'\) measure its trace by
\(m+2v_F(\Tr\gamma') .\)
At an induced least break \(l\le m/3\) this is \(\ge l\), with equality when \(l<m/3,\ l<2e_F\). Indeed the raw coefficient of odd order \(-m\) has difference from its conjugate of order \(-m+l\), by the uniformizer calculation. Its trace has that same order for \(l<2e_F\) and at least that order otherwise. The determinant character correction has relative order \(\ge m-2l\), and the ordinary ambiguity has relative order \(\ge a\), by the determinant on the ordinary group as in Lemma~\ref{calc:255uu}. For a primitive quadratic the same bound \(m/3\) follows over the tame cubic. Thus a measured trace of order \(k<\min(m/3,2e_F)\) forces least break \(k\): a smaller least break would give equality there. This criterion is unchanged on unramified extension.

Every minimizing polynomial has this trace weight \(\ge k\). In fact it differs from the initial one of break \(i_1>k\) by a normalized affine displacement of order \(>\delta/2\), and the linear component has odd weight, at least the smallest odd integer \(k>\delta/2\). Conversely varying that single trace digit freely stays in the minimizing set: the displacement is of order \(\ge k\), so the distance is at most \(m-k<R\), or one remains in the common ordinary group. Here \(m-k\ge a\) in the large scaling. In particular at a centre of trace weight \(>k\) add to the linear coefficient a term of weight \(k\) times a free residue lift. Every nonzero value gives precisely the already treated least break.

Fix \(Y,\Pi_0\) at this scale. If the trace weight equals \(k\), the comparison
is already proved. Otherwise prescribe at zero the whole
ordinary presentation of the centre and any finite list of extra
labels as in \eqref{eq:calculation-253}. Keep the norm fixed and
change the trace by \([x]\varpi^{(k-m)/2}\). On the resulting
ordinary fields extend the ordinary character of the centre and,
separately, the extra characters trivial above \(s\). The successive
additive digits of Lemmas~\ref{calcs:F1.21} and~\ref{calcs:F2.24}
give regular extensions through all the prescribed values at zero.
Use the same centre for the whole list. Multiplying its label by
each extra character gives tests at distance at most \(s\) from it.
At every nonzero \(x\) the count above realizes the entire list
on one inducing field of the new centre. The field is chosen at
that point. The determinant of the centre test on deep ground units
varies with the trace. Indeed on \(1+y\), \(2v_F y\ge a\), its quotient is
\(\psi_F([x]\varpi^{(k-m)/2}y)\), nontrivial for suitable \(y\)
of order \((m-k)/2\) when \(x\ne0\).

For the signed comparison we may normalize residue and uniformizer
actions by tame and unramified twists. The two variations are
constant on the ball by step~(5) of Lemma~\ref{calcs:F2.24} and
agree at the mark on \(P_0\) by the individual comparison there.
Use the fixed odd auxiliary degree \(c\) of that lemma,
with the mark on \(P_0\) as origin. Indeed \(2L_k<u\)
and \(D_k>L_k\ge k\), so \eqref{calc:253c} gives the
wild-irreducible marked tensor of slope \((2m+u)/8\).
Both moving tests are in its ball with \(p=\lfloor R\rfloor\).
Write \(A_x\) for the centre and \(A'_x\) for one of the
modified tests. Their digit sections need not be the ones
used in Step~2 of Lemma~\ref{calcs:F2.24}. To substitute
them into that family, first match the polynomial, then
match the principal digits from deepest to shallowest.
After matching a deeper group the quotient of prescriptions
on the next grade is an additive character. Its coefficient
is regular by Step~2 of Lemma~\ref{calcs:F1.21}, and using
it as the next free digit matches that grade. This works
also at \(x=0\) and requires no division by \(x\).

Over the residue extension of degree \(n\) denote the signed
arithmetic to compact discrepancy at a test by \(D_n\), and put
\[
 E_n(x)=D_n(A'_x)/D_n(A_x).
\]
Use \(n=1\) and sufficiently large odd primes \(n\nmid c\).
The fixed inverse at \(P_0\) lifts with \(Y\) by
Lemma~\ref{calcs:F1.30}. The auxiliary residue degree divides
\(c\), so the trace matrices of Step~4 of
Lemma~\ref{calcs:F2.24} apply in all these degrees.
Its Steps~1--4 evaluated on the two tests give \(E_n(x)^c\)
as a single polynomial trace phase. The common marked value
has cancelled. Neither the field chosen at a nonzero \(x\)
nor its inverse map occurs in this expression.

Let \(k_0\) be the residue field at the chosen scale and
\(k_n/k_0\) its extension of degree \(n\). After a common
Frobenius reparametrization the exponent is
\[
 2^{-B}\Tr_{W(k_n)/\mathbb Z_2} P([x])\pmod{\mathbb Z_2},
 \qquad P\in W(k_0)[X].
\]
For \(n>1\) as above and \(x\ne0\) the phase is one.
Take \(|k_n|-1>\deg P\) and sum over all nonzero
Teichm\"uller lifts. Only the constant remains, giving
\[
 n(|k_n|-1)\Tr_{W(k_0)/\mathbb Z_2}P(0)
                    \equiv0\pmod{2^B}.
\]
The multiplier is odd, so \(E_1(0)^c=1\). This uses the
prescribed ground data at zero and requires no comparison
at zero upstairs. The compact ratio is two-primary, so
the arithmetic ratio at zero now has finite order. The
finite-order argument in Step~5 of Lemma~\ref{calcs:F2.24}
makes it two-primary as well. Thus \(E_1(0)=1\), without
assuming whole-ball agreement in even degrees.
This proves \eqref{eq:calculation-253}, including variations which
change the original inducing field to its companion.

\proofstep{5}{Recovering the coefficients}\hypertarget{proofstep:6735651}{}  For either comparison with \(\Pi_0\), take \(P_i\) first. Where \(R/2<L_i\) use the direct case. Otherwise use the first-field centres and changes at that
field through distance \(R/2\) required by Steps~1--2 of
Lemma~\ref{calc:255vc}. At both ends the inverse at \(P_i\)
matches \(Y\) individually. The inverse at \(P_0\) matches
the variation by \eqref{eq:calculation-253}, since
\(R/2<L_k\) and \(R/2<a\). This gives
\eqref{eq:calculation-215} for those probes. For Step~3 use
also the original companion at the initial centre. In particular this holds for every ordinary label of height \(L_i\) at the original mark, since \(L_i<R/2<L_k\). For the further scalings needed for the close probes apply \eqref{eq:calculation-252} to these first-field probes. Indeed for \(p>L_i\) of distance \(s=2p-L_i\le R/2\) their odd arguments change by grade at least \(4(D_i-p)=2(R-s)\ge R\); for \(p\le L_i\) by at least \(4b_i>R\). These exceed \(4k-\delta\) with increasing margin. For clarity the free-trace argument itself only needs to be made at the chosen scale where \(k\) is the smallest allowed odd integer. The endpoint in Lemma~\ref{calcs:F1.28} is tested there. Thus both affine differences have relative order \(>R/2\) by Lemma~\ref{calcs:F1.28}, and Proposition~\ref{calc:255ta} gives a common coefficient. 

For each comparison with \(\Pi_0\) let \(\zeta_i\) be the
field-label quotient at this common coefficient. Apply
Lemma~\ref{calcs:F2.30} with \(P_i\) first and \(P_0\) second.
Use \(\Pi_0\) as the common compact input to that lemma.
The first inverse is exact on the first field and its companion,
and the second has the correct squares there. Thus
\(\zeta_i^2\) kills the factors \eqref{eq:calculation-216}
and the absolute marked argument by \eqref{calc:262a}.
The same low probes work over the towers of
Lemmas~\ref{calcs:F1.30} and~\ref{calcs:F2.1}, with arbitrarily
large scaling, scaled \(u\equiv3\bmod4\) and residue size at
least four. Indeed both inverses lift at their own marks,
and Proposition~\ref{calcs:F2.19} allows the common presentation
for the norm lift. These are exactly the separation hypotheses
of step~(1) of Proposition~\ref{calcs:F1.29} for \(\zeta_i^2\).
The endpoint uses the companion only at the initial scale.
Hence \(\zeta_i^2=1\) on the full field.

Write \(K/F\) for the scaling of step~(3) and restore the
ground letters. Fix a full ordinary presentation of one
original minimizing test and lift it to \(K\). This test is
common to the three classes there by the common minimizing
locus. Move each pair with \(\Pi_0\) to this full mark by
step~(2) of Proposition~\ref{calcs:F2.19}. The two resulting
coefficients for \(\Pi_0\) satisfy \eqref{eq:calculation-242}
by Lemma~\ref{calcs:F2.13}. Hence the three classes have the
same two truncations. By the last-column estimate of
Lemma~\ref{calcs:F1.28} they have the same recursive character,
so step~(2) of Proposition~\ref{calcs:F5.1} presents all three
at one coefficient. The comparison of two common coefficients
in Proposition~\ref{calcs:F2.19} preserves the trivial squares
of both quotients. Dividing them proves the assertion for
the two original lifts.

To descend, present the two original classes separately at
the chosen ground mark. Their embedded lifts are presentations
at that same lifted mark, so again satisfy
\eqref{eq:calculation-242} by intrinsic precision. If
\(r=e(K/F)\) and \(c=\varpi_K^{-(r-1)/2}\), we have
\(z_K=cz,\ b_K=cb,\ y_K=y\). Thus
\({\sf A}_K(cz)={\sf A}(z)\) and
\({\sf B}_K(cz)={\sf B}(z)\). Both valuations of differences
and both thresholds in \eqref{eq:calculation-242} scale by
\(r\). This gives a common ground recursive character and
coefficient by the same last-column argument.

Write \(\zeta\) for the ground quotient on that coefficient
field \(D\). The lifted quotient is now
\(\zeta\circ N_{DK/D}\) and still has trivial square. On
embedded elements this gives \(\zeta^{2[K:F]}=1\).
The group \(D^\times/(F^\times U_D^{(u+1)/2})\) has order
a power of two, since the valuation index is four and residue
units come from \(F\). As \([K:F]\) is odd, \(\zeta^2=1\)
also on the ground, including on valuations. At a common
coefficient the individual compact formulas
\eqref{calc:257b}, \eqref{eq:calculation-210}
and~\eqref{eq:calculation-211} now give identical squares
at every test. The argument includes \(i_1=m/3\) without
assuming a split projective group.
\end{proof}

\subsection{Inversion at the prescribed presentation}\label{finish:prop:fixedmark}

\begin{proof}[Proof of Proposition~\ref{prop:fixedmark}]
Fix the full ordinary presentation \(\mathfrak a\).
For \(u<m\), \eqref{calc:269b} realizes every
compact input at this presentation. For \(u\ge m\), use
the normalization of Proposition~\ref{calcs:F5.1}. If \(T_0\) is
induced, choose a least-break arithmetic presentation
\(T_0=\Ind_{P/F}\chi\), keeping \(P\) separate
from the ordinary coefficient field \(E\).

In the basis of Lemma~\ref{lem:quartic-common-restriction}
put $j_0=(u+1)/2$ and
$U_B^j=(1+\frP^j)\cap B^\times$ for
$B=\End_E(D)$. The recursive subgroup is
$H=U_B^{j_0}(1+\frP^{m+1})$. The simple character on it
and its extension on $U_D^1$ give the Heisenberg representation
on $U_D^1H(1+\frP^m)$. The computation in Proposition~\ref{calcs:E2.1} gives intertwining
and the extension to $D^\times H(1+\frP^m)$. For the
moving quadratic coefficient the two columns in Proposition~\ref{calcs:E2.6}--\ref{calcs:E2.9}, \ref{calcs:E3.53} give
a common multiplier subgroup. They retain the whole middle
matrix coefficient. The conjugate column is used at the second
field. This gives a character law on the units actually tested.

We specify the inverses given by these calculations.
\begin{enumerate}
\item For $u<2L$, recover the smaller quadratic $R$ of
Proposition~\ref{prop:fixedP} by its extended type over $P$.
For $u<m$ apply the field character correction of Lemma~\ref{calcs:E3.79}.
Its determinant defect has a linear and a quadratic term. The
ordinary determinant phase cancels the first, the trace
difference the second. The product calculation applies at
arbitrary valuation. The identity in Lemma~\ref{calcs:E3.81} gives composition under
a change of basis. In Proposition~\ref{calcs:E3.83} the integer $u-(m-i)$ is signed,
and its positive part is used only for subgroup indices.
Thus the formula also applies at the first inducing endpoint.
For $m\le u<2L$ the changed-label computation of Proposition~\ref{calcs:E4.8} and Lemma~\ref{calcs:E4.9}, \ref{calcs:E4.21}--\ref{calcs:E4.50} gives the inverse on the
moving field. The minimizing variation determines the principal
part, the ground restriction the residue part, and the signed
minimizing value the valuation part. These calculations compare
arbitrary tests by the rank-two functional equation over $P$.

\item Suppose $2L<u$. Put $N=2L+u$, $D=N/4$ and
$\eta=\chi/\chi^\sigma$. Apply Theorem~\ref{thm:modd} over
$P$ at Swan $N$. We separate the conjugation, determinant
and extension conditions.

For $u<m$ the first-field variations in
Lemma~\ref{calcs:F1.10} and Proposition~\ref{calcs:F1.13}
give the monic and the prescription on principal generators.
Proposition~\ref{calcs:F1.14} verifies the relations and
gives $Z^\sigma\simeq Z\eta$ after marked normalization.
Indeed a residual unramified twist in this conjugation
identity has square one by applying conjugation twice, since
$\eta^\sigma=\eta^{-1}$ and $Z$ has no unramified self-twist.
The marked root kills its $(N+4i)$-th power.
For $m\le u<2m$ use Propositions~\ref{calcs:F1.22}
and~\ref{calcs:F1.23} for the monic, principal character
and the same conjugation identity. At $u=m$ the trace and
norm calculation of Lemma~\ref{calcs:F1.24} allows the two
nominal leading levels to coincide.

In both cases the valuation of the label still has to be
fixed. The unramified twists of $Z$ preserving the marked
root have uniformizer values in $\mu_{N+4i}$, where
$N+4i=2m+u$ is odd. The determinant discrepancy of $\chi Z$
from $\omega\circ N_{P/F}$ is unramified with value in this
same group by Propositions~\ref{calcs:F1.17}
and~\ref{calcs:F1.25}, respectively. Twisting multiplies
this value by a fourth power, so exactly one choice gives
the prescribed determinant on $P$.

Now $\chi Z$ is invariant. Rescaling one intertwiner to
satisfy the square relation gives the two extensions,
differing by the character of $P/F$. Let $P'$ be the
companion of \eqref{calc:306a} and $F_2/F$ unramified
quadratic. Over $PP'=PF_2=P'F_2$ the two constructions
agree by Propositions~\ref{calcs:F1.18} and~\ref{calcs:F1.27}
in their respective ranges. Their common restriction is
irreducible by the slope $N/4$ after removing the inducing
line. Thus extensions of this restriction differ freely
by the four characters of $\Gal(PP'/F)$. The two independent
subgroups of order two give cosets meeting in exactly one
class. Its determinant is correct on both fields and hence
on $F$. Equivalently the character of $P/F$ restricts to
the nontrivial unramified quadratic on $P'$, changing the
odd standard there by $(-1)^N=-1$.

Finally Propositions~\ref{calcs:F1.20} and~\ref{calcs:F1.29}
recover the compact class and exhaust the arithmetic classes
modulo unramified translation. In the upper case
Lemma~\ref{calcs:F1.28} recovers the recursive character
before the field label is separated. Translation by an
unramified character commutes with the construction. It
leaves the principal prescriptions unchanged, and the
translated label and extension satisfy the same determinant
and marked comparisons by the twist law. On either side a
stabilizing twist has fourth power one by the centre and
$(2m+u)$-th power one by the marked factor. Thus the free
orbits correspond bijectively, and restriction to centre
$\omega$ gives the desired inverse there. If two different
least-break fields occur at $T_0$, the character of the second
restricts on the first to $\eta$ of height $L$, but restriction
at their common break $i$ gives height at most $i$. Thus $L=i$,
and the two self-twists and their product give the triple of
Proposition~\ref{calcs:F2.15}. Its equality of maps uses only
the fixed-pair inverses just obtained.

\item At a primitive mark use Proposition~\ref{prop:tamelabel}
over the cubic field. In the split range use
Proposition~\ref{calcs:E3.31}, \ref{calcs:E3.54} and the two-sided
primitive descent of Proposition~\ref{calcs:E3.65}. In the irreducible range first compare the
presentations over the projective inducing fields.
Use the induced maps of item~(2) at that scale, then
Proposition~\ref{calcs:F2.9} and Lemma~\ref{calcs:F2.10}.
The scalar probes of Proposition~\ref{calcs:F2.15} select
one projective map. Lemma~\ref{calcs:F2.16} compares
presentations at the fixed full ordinary mark, including
its valuation label. This suffices for the two inverse
operations in Proposition~\ref{calcs:F2.17}. The change
of ordinary mark in Proposition~\ref{calcs:F2.19} comes
after this descent. For a nonnormal cubic, the additional unramified
quadratic step is treated with the normalized companion sign.
Uniqueness of a square root is not used.
\end{enumerate}
Steps (1) and (2) in the proof of Proposition~\ref{calcs:F5.12}
verify the bounds used here independently of the descent at
$m=1,3$. In particular $2L+u\ge13$ in the nonsplit range at
the inducing scale. At $i=2e_F$ the trace of the field increment
vanishes, as checked after \eqref{eq:calculation-237} in the
proof of Proposition~\ref{calcs:F2.7}.
The induced injections and finite-fibre exhaustion, and the
two inverse descent operations at a primitive mark, prove
the two identities in Proposition~\ref{prop:fixedmark} at the prescribed \(\mathfrak a\).
\end{proof}

\chapter{Individual signs and the small even minima}\label{ch:signs}

The inverse at a fixed minimizing test recovers the two objects.
It remains to compare the individual local factors at every other
test. We use variation of the minimizing polynomial to determine
the signs in Theorem~\ref{thm:signs}. Theorem~\ref{thm:medge}
then treats $m=3$ and $m=1$, which were excluded from the
construction of Proposition~\ref{prop:fixedmark}.

\section{The individual signs at a fixed quadratic minimum}\runningguide{Part \thepart\quad\S\thesection\qquad The individual signs at a fixed quadratic minimum}
\label{sec:msigns}

Let $\delta=2m-u$ and take the maps of
Proposition~\ref{prop:fixedmark} with the determinant normalization.
For a character or an irreducible quadratic $Q$, write
\[
 J_Y(Q)=w_F(Y\otimes Q^\vee),\qquad
 J_\Pi(Q)=w_F(\Pi\times\rec_{\dim Q,F}^{-1}(Q)^\vee).
\]

\begin{theorem}[Individual factors at a fixed quadratic minimum]\label{thm:signs}
For every odd $m\ge5$ the pair at a fixed mark has
$J_Y(Q)=J_\Pi(Q)$ for every such $Q$.
\end{theorem}

The comparison for split restriction is proved in
Chapters~\ref{ch:lower-split} and~\ref{ch:upper-split}. For
irreducible restriction we vary the minimizing polynomial, keeping
the two representations fixed. This relates the values at distinct
tests. To determine the individual values we must also fix the
common sign. We carry this out in the next two sections and
complete the proof in \S\ref{finish:thm:signs}.

\section{Moving the minimizing polynomial}\label{app:F3}\runningguide{Part \thepart\quad\S\thesection\qquad Moving the minimizing polynomial}

First suppose \(m\le u<2m\) and \(2L_a<u\) at the
induced marks under consideration, as in
Proposition~\ref{calcs:F2.32}. We bound the change of field label
and use this bound to compare squares. Starting with
Lemma~\ref{calcs:F3.3} we treat \(2L<u<m\) by comparing the
arithmetic parameter with two quadratic references. We retain the
ramification hypotheses of the respective results.

\subsection{Transition between inverses and the signed discrepancy}

\begin{lemma}[The height of the transition between compact inverses]\label{calcs:F3.1}\label{calc:255wi}
In Proposition~\ref{calc:255wh} the quadratic field-label quotient \(\xi\) of the compact inverses at any two induced pairs, for the same \(Y\), satisfies
\begin{equation}\label{eq:calculation-254}
\fitmath{.86\linewidth}{{\xi(U_D^{\delta+1})=1 .}}
\end{equation}
Here \(D\) in the subscript is the compact quartic field and \(\delta=2m-u\). The cutoff does not use the two inducing breaks. More precisely, if one break \(i<\delta/2\) then both breaks are \(i\) and the cutoff is \(4i-\delta\). In the other case the auxiliary break of Proposition~\ref{calcs:F2.32} can be taken arbitrarily close to \(\delta/2\) in ground units.
\end{lemma}
\begin{proof}
\proofstep{1}{Constancy on the full smaller ball}\hypertarget{proofstep:6749870}{}  Keep the scale of Proposition~\ref{calcs:F2.32}, with \(k\) the smallest odd integer \(>\delta/2\), \(k<i\), \(L_k=m-2k>R/2\), and \(\Pi_0\) the inverse at the auxiliary pair. Then for any two minimizing tests \(Q,Q'\) at distance \(s<L_k\) their signed discrepancy quotients for \(Y,\Pi_0\) coincide. Only \(s\ge a\) needs to be added to \eqref{eq:calculation-253}.

At a centre induced from a least-break field of break \(k\), the ball through \(s<L_k\) consists of inductions from that same field. Indeed for \(s\ge a\) there are \(q^{s+1-a}\) ordinary polynomial classes and \(2(q-1)q^{a-1}\) labels per class at fixed determinant value on a uniformizer, as in Proposition~\ref{calc:255vd}. The product is exactly the number of inducing changes through height \(s\), without conjugate identifications. Thus the odd argument estimate \(4(D_k-s)>4k-\delta\) in Proposition~\ref{calcs:F2.32} applies. For a centre of larger trace weight vary the linear coefficient of both polynomials by the same digit of weight \(k\). Their mutual displacement of order \(m-s>2k\) is unchanged. In particular both acquire trace weight exactly \(k\) at every nonzero digit. Extend each of the two labels by the regular construction of Lemma~\ref{calc:255wa}, with its own prescribed value at zero. The two-variable quotient calculation there, restricted to this line, gives equality at zero as in Proposition~\ref{calcs:F2.32}. Tame and valuation variations cost nothing by Lemma~\ref{calcs:F2.24} and agreement on the original auxiliary field. This proves the assertion.

\proofstep{2}{Separation above the cutoff}\hypertarget{proofstep:6751484}{}  Compare the inverse at \(i>k\) with \(\Pi_0\), with a common coefficient by Proposition~\ref{calcs:F2.32}. Write \(B_i=4i-\delta=u-2L_i,\ B_k=4k-\delta\). Suppose the last principal grade \(T_0\) of the quotient exceeds \(B_k\); it is \(<R\) by recursive agreement. If \(T_0=B_i\), then \(R/2<L_i<L_k\). We use all the tests through \(L_i\) at the first mark on this field and its companion. Proposition~\ref{calcs:F1.27} gives individual agreement
for the first inverse on the inductions from these two fields.
Their union covers the endpoint ball by the count in
Proposition~\ref{calcs:F1.29}. The auxiliary inverse has constant
discrepancy on this ball since \(L_i<L_k\). Dividing the comparisons
by their values at the centre removes this constant. Thus \eqref{eq:calculation-216} holds on the full endpoint ball in that proof, which gives every digit at \(B_i\), a contradiction.

If \(T_0\ne B_i\) use further scalings of Lemma~\ref{calc:255ve}. For an additional inducing change \(p<L_i\) at a low first-field centre, the discrepancy of \(\Pi_0\) is unchanged by \eqref{eq:calculation-252}, since the change in the odd argument has grade \(\ge4(D_i-p)>B_i>B_k\). For \(p>L_i\) giving distance \(s=2p-L_i<R\) the same conclusion holds whenever \(u-2s>B_k\), by \(4(D_i-p)=u-2s\). The common monic and this sharper odd cutoff apply after scaling with the scaled \(k\), which need no longer be the smallest possible one. Thus for each of these changes the compact quotient kills precisely the ratio \eqref{eq:calculation-217} at any of the first-field centres. If \(T_0>B_i\) use the largest odd \(t\le T_0\); if \(T_0<B_i\) use the largest \(t\le T_0\) congruent to \(u-2\bmod4\), in scaled letters. In each case \(t>B_k,\ s=(u-t)/2>R/2\) with increasing margins. The two-centre or four-centre argument of Proposition~\ref{calcs:F1.29} now contradicts \(T_0\). We use the simultaneous degree construction before Proposition~\ref{calc:255vf} for the residue and ramification congruences.

We have proved the bound \(B_k\) for each of the two comparisons at this scale, hence also between the two original lifts. In taking the product use a common presentation, as at the end of Proposition~\ref{calcs:F2.32}; the transported quotient has the same filtration. Norm lift scales the last grade exactly, so in ground units the upper bound tends to \(\delta\). This proves \eqref{eq:calculation-254} for both breaks above \(\delta/2\). Here \(i>\delta/2\) implies \(m\ge3i>3\delta/2\), hence \(\delta<R\), even if the original \(R/2<L_i\).

For \(i<\delta/2\) use the same argument for \(T_0>B_i\) with the unsharpened Lemma~\ref{calc:255vj} on the first field. Both breaks are \(i\) by Proposition~\ref{calcs:F2.32}, and for \(L_i=i\) the weak presentations of Proposition~\ref{calc:255vk} and Proposition~\ref{calc:255vr} allow this comparison, as in Proposition~\ref{calcs:F2.32}. This time no endpoint test is needed. The two regimes exhaust the cases since \(\delta\) is odd.

\proofstep{3}{Variation bounds and the compact cutoff}\hypertarget{proofstep:6754269}{}  The squares used in the odd argument estimate come from
Lemma~\ref{calcs:F2.30}. In its notation \(j<L\) gives
\(D-j>b\) and \(2h-D-j>b\) for \(h>D\), while \(j=L\)
uses Corollary~\ref{calc:255wf}. For the three-field comparison at unequal breaks take the smallest odd \(k>\delta/2\) only after dilation. The strict limits needed for the free trace digit are \(k<i_a,\ k<2e_F,\ 4k-\delta<R\); the last holds because \(m>3\delta/2\). An odd quadratic field break \(k<2e_F\) is realized directly by the Eisenstein polynomial \(X^2+\varpi^{(k+1)/2}X+\varpi\), with derivative of valuation \(k+1\).

The two distance ranges considered here and in Proposition~\ref{calcs:F2.32} admit a single specialization. For \(s<a\) use one polynomial and the two labels; for \(a\le s<L_k\) use both polynomials. In either case change the linear coefficient in both by the same residue variable at weight \(k\). The displacement between the two is unchanged and has weight \(m-s>2k\) in the latter case. The two independent label sections are chosen at the initial parameter, retaining their prescribed relative height in the common-polynomial case. At a nonzero digit both tests now have least break \(k\), whenever the initial trace weights were larger. At height \(s<L_k\) the number of inducing changes at one prescribed determinant value is \(2(q-1)q^s\); in the polynomial range the compact count factors as \(q^{s+1-a}\cdot 2(q-1)q^{a-1}\), and below it there is just the common polynomial. The opposite Mackey term has height \(L_k\), so no two changes counted are conjugate. This verifies exhaustion of the small ball at the nonzero digit. Passage to zero requires the regularity for variable tests in Lemma~\ref{calcs:F2.24}, and applies to the quotient of the two normalized phases there. For further dilations the sharper grade estimate is applied with the scaled \(k\); the argument does not presume that \(k\) remains smallest.

\end{proof}

\begin{corollary}[Individual squares above the change of breaks]\label{calcs:F3.2}\label{calc:255wj}
For a least-break induced marking \(i>\delta/2\) in Proposition~\ref{calc:255wh}, all individual scalar and quadratic squares hold at this marking. In particular this works with no projective marking available.
\end{corollary}
\begin{proof}
We give the transfer at nonminimizing tests, where the representative in the angular formula matters.

We use the towers of Lemma~\ref{calc:255ve} and scaled letters.
Since \(m\ge3i>3\delta/2\), we have \(R=m-\delta/2>\delta\).
After dilation take the least odd \(k>\delta/2\) so that
\(k<i\le2e_F\) and \(4k-\delta<R\), as in
Lemma~\ref{calc:255wi}. Then \(2k<(R+\delta)/2<R\) and
\(m-2k>\delta/2\).
Choose quadratic characters \(\kappa_1,\kappa_2\) with independent
leading digits at \(k\), so that \(\kappa_3=\kappa_1\kappa_2\)
also has break \(k\). Indeed the residue degree can be enlarged,
and \(U_F^k/U_F^{k+1}\) injects into
\(F^\times/(F^{\times2}U_F^{k+1})\), since the first grade
of a square principal unit below \(2e_F\) is even.
Thus the two linear functionals on this grade extend. All three fields support minimizing tests by Proposition~\ref{calcs:F2.32}. For a fixed arithmetic \(Y\) let \(\Pi\) be its given inverse, and \(\Pi_a\) the inverse at the \(a\)-th auxiliary pair. We use a common coefficient and Lemma~\ref{calcs:F3.1} at this scale.

Let \(Q\) be a scalar or a nonminimizing quadratic, written as a positive test against the dual. The ratio of the compact answers for \(\Pi_a,\Pi\) is evaluation of a single quadratic label quotient on \(g_Q(\beta)\), up to inversion, by \eqref{calc:257b}, Proposition~\ref{calc:255as}, Proposition~\ref{calc:255bc}, Lemma~\ref{calc:255aw}; \(g_Q\) is the test monic, linear for a scalar. It is the same at \(Q\kappa_a\). It suffices to give representatives with
\begin{equation}\label{eq:calculation-255}
\fitmath{.86\linewidth}{v_D\big(g_{Q\kappa_a}(\beta)/g_Q(\beta)-1\big)>\delta .}
\end{equation}
For unequal depths, including a scalar, if the full testing depth \(t\le k\), both test monics divided by the corresponding power of \(\beta\) agree with 1 to quartic order at least \(4(m/2-k)>\delta\). If \(t>k\), use the same coefficient shifted by an ordinary scalar \(C\) of the quadratic character at height \(k\). For a scalar-dominant test one adds the coefficient on the lattice above half the dominant scalar height. For a minimal positive core of depth \(t\) the determinant twist there has just the trace law: the higher determinant term has order \(>t\), and the trace has order \(>t/2\). This gives the asserted representative, also at integral depth, with the field action twisted by norm. For a core of depth \(t\) already twisted by a lower scalar, use the sum of their ordinary scalar coefficients on this same lattice. Each linear factor at \(\beta\) now changes by relative ground order \(\ge\max(t,m/2)-k>\delta/4\), proving \eqref{eq:calculation-255}.

For equal depth let \(v<\delta/2\) be the displacement from the original minimizing mark in Lemma~\ref{calcs:E4.40}, \(p=m-v>R\). Take its normalized test coefficient \(\gamma_Q\). We use doubled ground orders in the next calculation. Write \(c=m-2k\), so \(p>2k\) and \(c>\delta/2\). The normalized trace weight of \(\gamma_Q\) is at least \(v\), since the original mark has trace weight at least \(i>\delta/2\) and the affine displacement has order \(v\). The change of the monic at \(\beta\) under \(\gamma_Q\mapsto\gamma_Q+C\) is
\(C^2+C\Tr\gamma_Q-2C\beta .\)
Relative to weight \(-2m\) this gains at least \(\min(2c,c+v,c+2e_F)>v+\delta/2\). The former evaluation gains exactly \(v\). Thus the contact is unchanged and \eqref{eq:calculation-255} follows.

Here the translated representative really is allowed. At \(v=0\) use the single cell. Otherwise use the normalized law of Lemma~\ref{calc:255uv}, Proposition~\ref{calc:255va} on increments of order \(>p/2\). After translation, in the same test field, corresponding affine increments satisfy \(x'=x+\Delta\) with \(\ord\Delta\ge\ord x+c\) since the normalized uniformizer changes by relative order \(c\). This is above \(m/2\), and \(\ord(x\Delta)>m\) since \(p+c>m\). The old label quotient is therefore \(\psi_F(\Tr(\gamma_Q\Delta))\), cancelling the change in its linear normalization. The new norm character on \(1+x'\) gives exactly \(\psi_F(C\Tr x')\), since the norm of the increment has ground order \(>p/2>k\) and its trace has order \(>p/4>k/2\). This cancels the rest of the normalization. Thus \eqref{eq:calculation-255} uses the true angular representative and does not ignore a midpoint correction.

Writing \(d(Q)\) for the arithmetic root divided by the compact root at \(\Pi\), the paired comparisons of Proposition~\ref{calcs:F1.27}
for the three \(\Pi_a\) now give simultaneously
\(d(Q)d(Q\kappa_a)=1 .\)
Indeed their compact transition factors at the two arguments are equal and square to one. All partners remain nonminimizing. Applying the second
relation at \(Q\kappa_1\) gives \(d(Q\kappa_3)=d(Q)\), whereas
the third at \(Q\) gives \(d(Q\kappa_3)=d(Q)^{-1}\).
Thus \(d(Q)^2=1\). On the minimizing set Lemma~\ref{calc:255wg} gives the squares at the smallest-break inverse, and Proposition~\ref{calcs:F2.32} transfers them to every inverse.

Finally take two relatively prime extension degrees of Lemma~\ref{calcs:F1.30}; the arithmetic tame power rule of Lemma~\ref{calcs:F5.3} and Proposition~\ref{calc:255tb} descend the squares for scalars and tests with wild-irreducible core. The two towers can be chosen avoiding each other's prime factors, by the simultaneous degree construction of Lemma~\ref{calcs:F2.1}. For unramified quadratic inductions use the scalar answer over the unramified quadratic by Proposition~\ref{calc:255wc}, Proposition~\ref{calcs:F2.20}, or use the product of the two scalar factors for a split test. This proves the assertion about powers, without yet removing their signs.
\end{proof}

\begin{lemma}[The signed discrepancy at unequal depths]\label{calcs:F3.3}\label{calc:255wk}
Assume \(2L<u<m\) and \(m>4e_F\), allowing primitive marks with \(L=m/3\). Put \(W=Y-T-T_\omega\) for the marked arithmetic map and its two quadratic references. At every quadratic full depth different from \(m/2\), the signed discrepancy \(w_F(WA)\) is independent of the test label. It has a regular expression on the full lower polynomial space and a regular expression on the upper reciprocal polynomial space, as specified below.
\end{lemma}
\begin{proof}
Set \(d=m/2,\ R=u/2\). Write \(T_\omega\) for the quadratic with the mark's ordinary coefficient and its label multiplied by \(\omega=\omega_\rho\) in \eqref{calc:269b}. In the tensor convention put
\(W=Y-T-T_\omega,\qquad D(A)=w_F(W A).\)
This is exactly the discrepancy at scalar inputs and at quadratic inputs of all full depths other than \(d\), by \eqref{calc:258a}, \eqref{calc:275a}. In particular \(\det W=1\). We use the actual \(Y\) of the marked maps. We first remove the test label. The resulting formulas
will allow us to vary the two coefficients of the test polynomial
independently in Proposition~\ref{calcs:F3.4}.

\proofstep{1}{The block and its determinant}\hypertarget{proofstep:6764002}{}  Take one odd tame auxiliary extension as in \eqref{calc:243a}. For now work there, with scaled notation and true restrictions, and over its unramified extensions. As in Lemma~\ref{calc:255wa} write
\begin{equation*}
\fitmath{.987\linewidth}{Y=\Ind_{H/F}(\nu V),\quad
 B=m-j,\quad h(\nu)=B,\quad U=T_H/\nu,\quad
 \Sw_H U=\Sw_H V=r<2B ,}
\end{equation*}
where \(H/F\) is quadratic of break \(j\), and \(r\) is odd. The two true lifted quadratic references \(T,T_\omega\) still have one ordinary coefficient with relative label of height \(\le R\), by the rank-two lift in Lemma~\ref{calcs:F2.24}. Define
\begin{equation*}
\fitmath{.987\linewidth}{w=4j+r-2m,\qquad q=u-w,\qquad
    c=R-j,\quad D_0=r/2,\quad \Delta=B-D_0=j-w/2 .}
\end{equation*}
Then
\begin{equation*}
\fitmath{.86\linewidth}{\begin{gathered}
       S_H(V,U)=r+q,\qquad 0<q<r,\qquad 0<w\le R,\qquad
       p_H=m-2j+w>R,\\
       0<c<(m-2j)/2,\qquad c+\Delta=q/2,\qquad
                 2B-D_0-q/2=m-R=B-c .                            
 \end{gathered}}
\end{equation*}
By \eqref{eq:calculation-247}, \(q=2m+u-4j-r=u-w\)
lies strictly between \(0\) and \(r\). Induction gives
\(p_H=S_F(T,\Ind\nu)-m=r+2j-m\), so
\(2(p_H-R)=r-q>0\). The character \(\kappa_H\) fixes \(Y\), hence \(T\kappa_H\) is minimizing. Restricting the pair of \(T\) with itself gives
\(S_F(T,T)+S_F(T,T\kappa_H)=4j+S_H(U,U)=4j+r .\)
The self pair Swans are \(m,r\), respectively (the adjoint calculation, or \eqref{calc:241c} in a least-break presentation after tame splitting). Thus \(w\) is the distance of \(T,T\kappa_H\), positive by oddness and the common ordinary group. In particular \(7j\le 2m+w\le2m+R<7R\), since
\(r\ge3j\) and \(R>L\ge m/3\). Thus \(j<R\).
The two margins used below are
\[
 (m-2j)/2-c=m/2-R>0,\qquad B-2c=m-u+j>0 .
\]
They depend on \(u<m\), independently of \(e_F\).

Set \(\tau=\det V/\det U\). With a conductor-one normalization on \(H\), use quadratic coefficients \(v,z\) for \(V,U\) and put \(l=\Tr v-\Tr z\). Then \(h(\tau)\le q/2\), and \(l\) is an ordinary coefficient for \(\tau\) on ground orders \(>D_0/2\). For \(q<D_0\) take the same coefficient for both quadratic types: the quotient label has height \(q\), by \eqref{calc:268b}. Otherwise use the displacement \(r-q\) in quadratic orders. The two monic coefficients then differ with gain at least \(D_0-q/2\) in \(H\)-orders, by \eqref{calc:270d}. The determinant on orders \(>D_0/2\) is given by the trace, and \(\ord_H l\ge-q/2\). These assertions give both bounds, including when the quotient determinant is much shallower than its allowed height.

Put \(R_\lambda=\Ind_{H/F}(\nu\lambda)\). Then \(R_\tau,R_1\) have one ordinary coefficient \(\gamma_0\) with a relative label of height \(\le R\). Indeed Mackey bounds their distance by
\(\max(q/2,q-(m-2j))\le R\)
since \(p_H>R\). This also covers a cancellation in the conjugate term. Thus rank-zero induction gives an exact identity
\begin{equation}\label{eq:calculation-257}
\fitmath{.86\linewidth}{{D(A)=w_H(ZS)\,
       w_F((R_\tau-R_1)A)\,w_F((T\kappa_H-T_\omega)A),\qquad
 Z=V-U-\tau+1,\quad S=\nu A_H .}}
\end{equation}
Both ground differences use one quadratic coefficient apiece. For a scalar or quadratic of full depth \(t\ne d\), with monic \(g_A(X)=\det(X+G_A)\) in the tensor convention, each contributes just the inverse relative label on \(g_A(\gamma_*)\), with \(\gamma_*\) the corresponding coefficient. This is the unequal quadratic resultant or its scalar version. It remains valid with a dominating scalar and for split inputs. Formula \eqref{eq:calculation-257} also applies to a quadratic at \(t=d\) with full pair Swan \(2m\) against \(T\): the other reference has the same leading square, by \(p_H>R\), and the full-contact cell \(v=0\) gives the same quotient. Here \eqref{eq:calculation-257} computes the displayed virtual root.

\proofstep{2}{Removing the high test action}\hypertarget{proofstep:6767815}{}  Write \(b=\max(m,2t)-j\). In all these cases \(S\) has full depth \(b\), with both constituents there if split. This is immediate at unequal depths by upper numbering. At equal depth it follows by induction against \(R_1\) and full pair Swan. We use \(G\) for its scalar or quadratic coefficient on \(H\). Its depth is \(b\ge B>D_0\). In the following signed list use the two quadratic field actions, \(\tau\) and the trivial line, with coefficients \(v,z,l,0\) respectively and signs \(+,-,-,+\). Write \(\lambda_\alpha\) for the actions with those signs in products. The scalar coefficient \(l\) may be used on grades \(>b/2\) by the preceding trace assertion; the translation formula \eqref{eq:calculation-315}
uses the rank-one and rank-two calculation immediately following
that display with heights \(b>D_0\). On the middle shell the order
is at least \(b/2>D_0/2\), and the second minor has order at least
\(b>D_0\). This use of the formula requires only the two ordinary
laws and the translated standard integral. Define
\begin{equation*}
\fitmath{.987\linewidth}{\mathcal R(X)=\frac{N(1+vX)}{N(1+zX)(1+lX)} .}
\end{equation*}
At \(X\) of weight \(b\), coefficientwise,
\begin{equation}\label{eq:calculation-258}
\fitmath{.86\linewidth}{\ord(\mathcal R-1)\ \ge\
                    2b-D_0-q/2=B-c+2(b-B)>b/2 .}
\end{equation}
The linear term vanishes, and the norm difference and \(l\Tr z\) have order \(\ge-D_0-q/2\); the cubic term gains the further \(b-D_0\). Consequently for the reciprocal eigenvalues \(x_a\) of \(G\) the signed answer is
\begin{equation}\label{eq:calculation-259}
\fitmath{.86\linewidth}{w_H(ZS)=
 \psi_H^\circ\left(-\sum_a(\mathcal R(x_a)-1)/x_a\right)
                \prod_\alpha\lambda_\alpha\left(
                            \prod_a(1+\alpha x_a)\right)^{-1}.}
\end{equation}
Indeed, apply the unequal quadratic and line formulas
as in the proof of \eqref{eq:calculation-179}, using
\eqref{eq:calculation-315} for scalar shifts. The signed
dimension and trace of the source list both vanish, so the
higher standard and the trace phase cancel. The remaining
higher action is inverse evaluation on \(\mathcal R(G^{-1})\),
ordinary by \eqref{eq:calculation-258}. Its linear trace
gives precisely the displayed additive factor. On a scalar-dominant core the ordinary trace law on this increment follows by multiplying the core action and the scalar norm action. The common determinant removes the product of the test eigenvalues. The formula is symmetric, requiring no diagonalization in a valuation estimate.

Only relative precision through \(c\) on the reciprocal polynomial, from the weights \(b,2b\), is necessary in \eqref{eq:calculation-259}. Indeed a change with gain \(k>c\) changes the additive sum by order at least \(k+b-D_0-q/2>0\), by the integral power-sum formulas. The change of each quadratic field argument has order \(\ge k+b-D_0>q/2\). If \(q<D_0\) use the common coefficient and the quotient character of height \(q\) in quadratic grades; \(l=0\). Otherwise both actions on this change are ordinary. The line action also is ordinary since \(k+b-q/2>D_0/2\). To see cancellation there let \(P(X)=\prod_a(1+Xx_a)\). The total linear phase uses the signed trace of
\(\alpha\,\Delta P(\alpha)/P(\alpha).\)
For every \(n\ge2\) the signed sum of \(n\)-th powers of the source roots has order \(\ge-(n-1)D_0-q/2\), by the same monic difference bound and the integral Newton identities. The displayed expansion starts at \(n=2\), with coefficients of orders at least \(k+(n-1)b\). This gives strictly positive order as claimed. This precision argument uses the cancellation of the two ordinary actions even when neither change separately has trivial phase.

\proofstep{3}{Recovering the reciprocal polynomial by transfer}\hypertarget{proofstep:6771147}{}  Take \(\psi_H^\circ(x)=\psi_F(\Tr_{H/F}(s x))\), \(\ord_H s=-j\). Take \(C_\nu\) a raw coefficient of \(\nu\) of order \(-m\). There is a filtered multiplicative map \(\mathcal W\) from the ordinary field of \(\gamma_0\) to \(H\), modulo units of order \(>c\), fixing ground elements, with
\begin{equation}\label{eq:calculation-260}
\fitmath{.86\linewidth}{\begin{aligned}
     \det G &\equiv s^{-a_A}\mathcal W(g_A(\gamma_0)),\\
     \tr G &\equiv (a_A C_\nu+\tr G_A)/s ,
                           \qquad a_A=\dim A .                   
 \end{aligned}}
\end{equation}
The first congruence is multiplicative through \(c\); the second is additive with error of order \(>-b+c\). The first suffices for a line.

For detail, for every \(\lambda\) of height \(\le c\), \(R_\lambda/R_1\) in the ordinary presentation means a relative field label \(\alpha_\lambda\) of height \(\le c\), by Mackey since \(c<(m-2j)/2\). The scalar test at each \(C\) gives
\begin{equation*}
\fitmath{.987\linewidth}{\alpha_\lambda(\gamma_0+C)
         =\lambda(C_\nu+C+a_C),\qquad
 \psi_H(a_C x)=\psi_F(C N x)
         \quad (\ord_H x>(\max(m,2h)-j)/2),}
\end{equation*}
with \(h\) the scalar height, and zero shift at integral \(C\). Indeed this is the strict shallow variation of the high Tate standard, as in \eqref{eq:calculation-165}. Just \(c<B/2\) is needed in that variation. The adjoint exists by the cross trace estimate of \eqref{eq:calculation-162} and has order \(\ge-j-h\); it is zero when \(h\le(\max(m,2h)-j)/2\). The identity on integral shifts uses the same high lattice. On ground elements \(\alpha_\lambda=\lambda\). Every nonzero element of the ordinary quadratic field is
either ground or a ground multiple of \(\gamma_0+C\).
The evaluations are multiplicative in \(\lambda\), and
characters trivial above \(c\) separate the classes in the
corresponding quotient of \(H^\times\). Thus the prescribed
arguments give a well-defined multiplicative map to that
quotient. For an increment of odd order \(k\le c\) the added adjoint in affine coordinates has order \(\ge(m-2j+k)/2>k\); the same estimate above \(c\) preserves the truncation. This proves the filtration assertion. The formulas also hold with unramified norm lifts by the same trace calculation as in Lemma~\ref{calcs:F1.10}.

Varying \(S\) by these \(\lambda\)'s in its standard root gives \(\lambda(\det G)^{-1}\) at conductor one. At the raw character the argument is \(s^{a_A}\det G\). By induction the same variation is \(\alpha_\lambda(g_A(\gamma_0))^{-1}\), proving the first line of \eqref{eq:calculation-260}. For the second congruence, test the determinant on increments \(x\) of \(H\)-order \(\ge b-\lfloor c\rfloor\). This is above \(b/2\). The norm term \(Nx\) has ground order \(>t\), since \(b-c=\max(m,2t)-R>t\); the trace term has order \(>t/2\). Thus the determinant formula on this lattice gives precisely the second congruence. This proves \eqref{eq:calculation-260}.

Over the auxiliary field, \eqref{eq:calculation-257}--\eqref{eq:calculation-260}
give identical signed discrepancies at any two inputs with the
same indicated polynomial. The regular extension and descent
to \(F\) remain to be proved. We complete the proof of the lemma
in the first two steps of Proposition~\ref{calcs:F3.4}, using
only these auxiliary identities and their precision bounds.
\end{proof}

\subsection{Scalar variation and fourth powers}

\begin{proposition}[Transfer of the scalar table and fourth powers]\label{calcs:F3.4}\label{calc:255wl}
In Lemma~\ref{calc:255wk} let \(F\) again be the original field. The following hold for \(2L<u<m\).

\noindent\(\bullet\)\enspace If \(D(\mu)^n=1\) for every scalar over the unramified extensions, with actual restrictions and trace characters, then \(D(A)^n=1\) at every quadratic input of unequal full depth, also with primitive or scalar-dominant core. In particular this works with \(n=1\). It suffices to use all large odd prime residue degrees and their doubles. The transfer is signed when the scalar hypothesis is signed.

\noindent\(\bullet\)\enspace Unconditionally \(D(\mu)^4=D(A)^4=1\) for all scalars and all those quadratic inputs. This includes the individual scalar answers at induced markings of every least break. There is no residual odd-order ambiguity.

Here and below the references in \(W\) are true Weil inputs so the statement of the first part does not require an unmarked lift theorem.
\end{proposition}
\begin{proof}
\proofstep{1}{Polynomial trace phases in test coefficients}\hypertarget{proofstep:6775419}{}  Work first after the auxiliary odd extension in Lemma~\ref{calcs:F3.3}, in scaled notation. For rank two on the low side put \(g_A(X)=X^2+pX+n_0\), with \(p,n_0\) of weights at least \(-d+1/2,-2d+1\). Then \(g_A(\gamma_*)/\gamma_*^2\) is principal for every reference. Factor out the fixed \(\gamma_*^2\) in \eqref{eq:calculation-257}, \eqref{eq:calculation-260}. The remaining expression is a polynomial trace phase in the residue digits of \(p,n_0\), to fixed finite precision, with inverse Frobenius allowed.

In fact, on a principal element \(a_0+a_1\gamma_0\), \(a_0\) a principal unit and \(v_Fa_1>d\), the correction to \(a_0+a_1 C_\nu\) in \(\mathcal W\) is determined through order \(c\) by
\begin{equation*}
\fitmath{.987\linewidth}{\psi_H(d_* x)=\psi_F(a_0a_1 N x)
                        \quad (v_H x\ge-j-\lfloor c\rfloor).}
\end{equation*}
For \(a_1\ne0\), factor out \(a_1\) and use the affine
formula of Lemma~\ref{calcs:F3.3} at \(C=a_0/a_1\). Put
\(h=v_Fa_1\). On the displayed lattice,
\[
 v_H(a_1x)\ \ge\ 2h-j-\lfloor c\rfloor
       \ >\ (2h-j)/2 ,
\]
since \(2h-j\ge B+1>2c\). Substituting \(a_1x\) in that
formula changes \(C N(a_1x)\) into \(a_0a_1 N x\).
The lattice is fixed even when \(h\) varies. Thus \(d_*\) is regular also at \(a_1=0\) by the fixed-lattice dual coefficient calculation of Lemma~\ref{calc:255uu}. The same proof works with an arbitrary unit \(a_0\). Inversion at fixed leading digit and the power sums in \eqref{eq:calculation-259} are regular, since \(B>D_0\). This proves the assertion with the fixed multiplier at zero retained.

On the high side put \(P=p/n_0,\ N=1/n_0\), and use the entire affine space of weights at least \(d+1/2,2d+1\), respectively. In \eqref{eq:calculation-257} the two factors at \(n_0\) cancel: their ground restrictions multiply to 1 by the determinant of \(W\) and \(\det Z=1\). In \eqref{eq:calculation-260} the two reciprocal coefficients, trace and norm of the inverse, are
\begin{equation*}
\fitmath{.987\linewidth}{s(2C_\nu N+P)/J,\qquad s^2 N/J,\qquad
               J=\mathcal W(1+P\gamma_0+N\gamma_0^2) .}
\end{equation*}
This uses \(\mathcal W(n_0)=n_0\). Thus there is no pole even at \(N=0\). The weights of the two expressions are at least \(B+1,2(B+1)\) in \(H\)-orders. In both calculations regularity follows by using the right sides of \eqref{eq:calculation-260} directly, choosing the precision of \(\mathcal W\) through \(c\) on the principal factor. The precision proof in Lemma~\ref{calcs:F3.3} allows any such representatives. No change of additive character occurs in \eqref{eq:calculation-259}, since \(Z\) has trivial determinant and dimension zero.

\proofstep{2}{Descending the auxiliary tame calculation}\hypertarget{proofstep:6777835}{}  For parameters from the original ground the virtual root in \eqref{eq:calculation-257} is \(D(A)^{[M:F]}\) with \(M\) the odd tame auxiliary field. Indeed all summands before subtraction have the same slope, the tame permutation has unramified determinant, and the virtual rank and Swan vanish. For equal full contact \(v=0\) the same rule holds. The low or high variables of the original ordinary test can be substituted directly: quadratic tame lifting gives the embedded coefficients with trace normalization by \eqref{calc:287b}, Lemma~\ref{calc:255wa}, including a scalar shift by ordinary linearization. For unramified induction the same argument uses the ordinary coefficients of the two lines. For the equal-depth full-contact assertion the reciprocal norm in \eqref{eq:calculation-260} is taken at the actual argument of fixed order, so only independence of the label is needed there. In the substitution over residue degrees prime to the residue degree of \(M\), use a fixed basis for that residue extension, as in Lemma~\ref{calcs:F2.24}, so the polynomial trace description holds in the original residue variables. This includes the doubles of large odd primes.

We check the removal of odd factors. At the base the discrepancy is unchanged by a tame or unramified twist of the test. Over \(M\) this follows from \eqref{eq:calculation-257}--\eqref{eq:calculation-260}, by the unchanged ordinary coefficient; for a tame core use the same zero or integral convention to the required precision. Apply \cite[(4.21.3)]{DeligneHenniart} to the virtual twisting class and intersect with the ground. This application uses all tame lines over \(M\). The two quadratic references have the same individual tame twisting class against the test by the quotient of their ordinary formulas. We can therefore also twist those two references by opposite tame lines. Normalize \(\det Y\) to two-power order by a common tame and unramified twist of the three sources, then normalize the two reference determinants by opposite such twists, using \(\det W=1\). Normalize the test determinant as well. For wild-irreducible inputs the argument of Proposition~\ref{calc:255vw} now applies: conjugating by an automorphism fixing the dyadic roots changes each input by an unramified twist of two-power order, hence changes the root by a two-primary factor. In \eqref{eq:calculation-257} the product of the two relative ground labels is two-primary on the indicated arguments. Above the depth the ground factors cancel. Below, \(\gamma_0^2,\gamma^2\) are the same ground element
times principal units, by positive displacement. For a scalar
test this shows that the square of the product of the two label
values has two-power order, hence so does the product. At full contact the same statement holds for the two monic evaluations since the leading squares coincide. In \eqref{eq:calculation-259} all arguments are principal. Hence the odd-degree power is two-primary. Inversion on the odd roots of unity now shows that \(D(A)\) itself is two-primary. At an unramified quadratic induction one can instead work with the scalar discrepancy over the unramified quadratic and use rank-zero induction. Consequently equal auxiliary values give equal ground
values, since the lifting degree is odd. The regular description
also descends on the residue extensions used below. Indeed all
variable factors after division by the value at a fixed genuine
input on the same side are characters of principal units to bounded
precision and additive
characters on bounded lattices. Their orders divide a fixed
\(2^a\), since the lengths of the filtrations are independent
of the residue degree and each additive grade has exponent two. Raising the ratio to an inverse of
\([M:F]\) modulo \(2^a\) recovers the ground ratio. This
completes the proof of Lemma~\ref{calcs:F3.3}.

\proofstep{3}{From scalars to quadratic inputs}\hypertarget{proofstep:6781017}{}  Return to the original field and write \(F_f/F\) for its
unramified extension of odd prime degree \(f\). Set
\(a_-=(m-1)/2,\ a_+=(m+1)/2\). The integral coefficient
pair to be varied is
\[
 (b_1,b_2)=
 \begin{cases}
  (\varpi^{a_-}p,\ \varpi^{2a_-}n_0)& t<d,\\
  (\varpi^{-a_+}P,\ \varpi^{-2a_+}N)& t>d .
 \end{cases}
\]
These are the coefficients of the monic polynomial of the
scaled roots on the lower side and of the scaled reciprocal
roots on the upper side. The bounds follow from
\(2t\in\mathbf Z\) and \(t\ne d\), including half-integral
test depths. No extension of the field is needed to form them.

For an arbitrary given pair \(\mathbf b=(b_1,b_2)\), interpolate
in the coefficients over \(F_f\). With \([z]\) the
Teichm\"uller lift of a residue parameter, take
\[
 \mathbf b(z)=\mathbf b+[z]\big((1,1)-\mathbf b\big).
\]
The reduced monic polynomial is separable with nonzero roots
precisely when both reduced coefficients are nonzero. Indeed its
derivative is the first coefficient in residue characteristic
two. At \(z=1\) both coefficients are one. There are consequently
at most two exceptional parameters, uniformly in \(f\).

At every other parameter Hensel lifting gives two units either
over \(F_f\) or in a single orbit over \(F_{2f}\). Undo the scaling,
and also invert on the upper side. Take the negatives of the
resulting roots as scalar coefficients, since our tensor
convention is \(g_A(X)=\det(X+G_A)\). Each coefficient
specifies an ordinary character on the strict upper half of
its unit filtration, which extends to a scalar character.
In the nonsplit case take conjugate characters. Their leading
digits are distinct, so the two characters form a genuine
unramified induction. In the split case multiply the two scalar
answers. In the nonsplit case induction for the virtual source of
rank zero gives the scalar answer over \(F_{2f}\). This is why
the hypothesis includes the doubles of the prime degrees.

Let \(M\) be the auxiliary odd tame extension in step~2. Take
\(f\) larger than \([M:F]\). The expression of step~1 after
base change to \(MF_f\), raised to the \(n\)-th power, is now
one off the exceptional set. Divide by its value at \(1\) to
cancel the fixed multiplier. The remaining character arguments
are principal units, and the precision bounds in
\eqref{eq:calculation-258}--\eqref{eq:calculation-260} fix the
number of required digits independently of \(f\). Thus the
additive phases have bounded two-power order. The substitutions
are polynomial in \([z]\) to this precision, with a bounded
number of inverse Frobenius operations. Clearing these by a
Frobenius change of parameter preserves \(0,1\) and the bound
on the exceptional set. Lemma~\ref{lem:bounded-diff} gives the
identity at \(z=0\) as well.

At that point the input is the given ground polynomial.
By step~2 and unramified restriction we have proved
\(D(A)^{n[M:F]f}=1\). The discrepancy is two-primary and both
extra degrees are odd. Hence \(D(A)^n=1\), with its sign.

\proofstep{4}{Obtaining the fourth powers}\hypertarget{proofstep:6782620}{}  For an induced marking let \(\kappa\) denote its character of break \(i\), with \(L=m-2i\ge i\). Propositions~\ref{calcs:F1.15} and~\ref{calcs:F1.18}
give the paired scalar identity \(D(\mu)D(\mu\kappa)=1\), since
the determinant has been fixed. We show that the two individual
values have the same square. We use \eqref{eq:calculation-257} after the auxiliary extension, retaining scaled letters. The scalar coefficients differ by an element of ground order \(\ge-i\): above \(i\) add an ordinary coefficient on the common lattice and at or below \(i\) use the height bound. Consequently at either reference the arguments differ multiplicatively by order at least \(L\) in quadratic orders. Their squares agree through \(R\). Indeed
\[
 2L\ge2m/3>R,\qquad
 L+2e_F\ge L+i>m/2>R ,
\]
using \(i\le2e_F\) and \(m=L+2i\). Thus neither square
estimate requires a lower bound on \(m/e_F\). In \eqref{eq:calculation-260} the high scalar coefficients agree relatively to at least order \(L\) up to the precision \(c\), by the filtration of \(\mathcal W\). If \(L>c\) use Lemma~\ref{calcs:F3.3} directly. Otherwise the relative change of the argument at \(\alpha\) in \eqref{eq:calculation-259} has increment \(z_\alpha\) of order \(\ge L+b-D_0\). Its square as a unit has increment \(2z_\alpha+z_\alpha^2\) of order \(>q/2\) since \(2L,L+2e_F>c\) and \(c+\Delta=q/2\). In the common-coefficient case this kills the quotient label; in the other case use the ordinary laws. In detail the coefficients of \(\alpha^{n-1}\) in the expansion of that squared increment have order at least \((n-1)b+\min(L+2e_F,2L)\) for \(n\ge2\). The power-sum estimate of Lemma~\ref{calcs:F3.3} kills the combined linear phase. The additive phase in \eqref{eq:calculation-259} likewise vanishes in the squared variation by \(L+2e_F>c\). Thus the squares are equal, giving the individual fourth powers. This works also over the residue fields needed for transfer: by Proposition~\ref{calc:255wc}, Lemma~\ref{calc:255ve} the marked construction commutes with these lifts and the lower compact reference ratio lifts by norm. At a primitive marking use Corollary~\ref{calc:255wf}, also after the unramified quadratic and large odd residue extensions as in Proposition~\ref{calc:255wd}. The first assertion with \(n=4\) now gives every unequal quadratic fourth power. No extension of the valuation range of a signed theorem is being used here.
\end{proof}

\begin{proposition}[An undetected character in the unequal-depth data]\label{calcs:F3.5}\label{calc:255wm}
There is a precise limitation on using Lemma~\ref{calc:255wk}, Proposition~\ref{calc:255wl} alone to finish the scalar comparison. Work with an induced mark and \(2L<u<m\). Even if one uses all the individual unequal-depth inductions from every field in \eqref{calc:306l}, their full-contact \(v=0\) cells at depth \(d\), all unequal-depth partner products, the determinant, and even all individual squares, there is room for a nontrivial modification of the scalar table. It persists over unramified extensions. The example uses actual quadratic references.
\end{proposition}
\begin{proof}
Let \(\eta\) be any quadratic character of the ordinary mark field \(E\) killing \(F^\times U_E^i\). In the virtual calculation replace \(T_\omega\) by \(T_{\omega\eta}\). The two references have the same determinant. At each unequal-depth test the change in \(D(A)\) is
\begin{equation}\label{eq:calculation-261}
\fitmath{.86\linewidth}{\eta(g_A(\gamma)) .}
\end{equation}
This is the ordinary quotient of the two genuine quadratic resultants. It holds also at the distinct leading cell \(v=0\). It is a square root of unity and has exactly the regularity on polynomials in Proposition~\ref{calcs:F3.4}.

Write \(t\) for the testing depth and \(p\) for the trace of a quadratic test. For an induction from a least-break field of \eqref{calc:306l} one has
\(2\max(t,d)+2v_F p\ \ge\ i .\)
Indeed for \(t>i\) the line height is \(2t-i\), so its determinant after induction has height \(\le\max(i,\lfloor t-i/2\rfloor)\) by restriction to ground units and the quadratic determinant character. The trace is ordinary on orders \(>t/2\), and the bound follows using \(m\ge3i\). For \(t\le i\) use \(v_F p\ge-t\). Split inductions with unequal constituent depths here have both depths \(\le i\). The same trace weight bound holds for \(\gamma\). Thus \(\gamma^2\) is a ground element times \(U_E^i\), and in \(g_A(\gamma)=\gamma^2+p\gamma+n_0\) the trace term has gain at least \(i\) from the dominant order. There is no leading cancellation at unequal depths or at \(v=0\). Consequently \eqref{eq:calculation-261} is one on every indicated induction.

For arbitrary unequal-depth partners the two changes \eqref{eq:calculation-261} are identical. Indeed a twist by any of the marking characters of height \(i\) changes the coefficient by at most that height, using ordinary scalar addition when \(t>i\) and the depth bound otherwise. For \(t>i\) each linear factor evaluated at \(\gamma\)
has ground order \(-\max(t,d)\), since \(t\ne d\). Its relative
change has \(E\)-order at least \(2(\max(t,d)-i)\ge L\).
For \(t\le i\) the roots have ground order at least \(-i\),
so both monic evaluations divided by \(\gamma^{\dim A}\)
belong to \(U_E^L\). Thus the ratio of the two evaluations belongs
to \(U_E^L\subseteq U_E^i\), also for a scalar. Thus the partner products are unchanged. These calculations persist by unramified norm lift.

Yet choose \(\eta\) nontrivial at grade 1 and trivial at grade 2, with \(\eta(\gamma)=1\). This is possible since \(i>1\), the first unit grade modulo ground units is the additive residue field, and \(\gamma^2\in F^\times U_E^i\) with \(\gamma\) of odd valuation. On scalar coefficients \(C\) of height \((m-1)/2\), the units \(1+C/\gamma\) run through every nonzero first digit. Thus \eqref{eq:calculation-261} changes an actual signed scalar value, even though its untwisted value is one.

This example makes no assertion that \(\omega\eta\) occurs as the centre of the relative quadratic for the same compact input. In that problem \(\omega\) is fixed by the full positive-contact comparisons. What is missing is a signed relation between those comparisons and the arithmetic block expression \eqref{eq:calculation-257}--\eqref{eq:calculation-260}. The unequal and distinct-leading data just listed cannot supply that relation by themselves.
\end{proof}

\begin{proposition}[The scalar discrepancy as a field character]\label{calcs:F3.6}\label{calc:255wn}
In the range \(2L<u<m\) and the setup of Lemma~\ref{calc:255wk}, there is a unique character
\(\epsilon\) of \(E^\times/(F^\times U_E^{\lfloor u/2\rfloor+1})\) such that
\[
D(A)=\epsilon(g_A(\gamma)).
\]
This holds simultaneously for every scalar, every quadratic of unequal full depth, and every equal-depth quadratic with distinct leading square. Thus the arithmetic relative centre is \(\omega/\epsilon\). The character law alone does not show that this centre equals \(\omega\).
\end{proposition}
\begin{proof}
\proofstep{1}{Precision of the reciprocal polynomial calculation}\hypertarget{proofstep:6789233}{}  Use the reciprocal expression of Lemma~\ref{calcs:F3.3}
with the precision established there and the regular extension
of Proposition~\ref{calcs:F3.4}. We record two further bounds
for the character calculation below.

For \eqref{eq:calculation-266} the adjoint is negligible at the required depth because \(L_H/2>c\) and \(k/2\ge\Delta\), so \((L_H+k)/2>c+\Delta=q/2\). In \eqref{eq:calculation-268} changing the constant of the reciprocal pencil costs the additional \(2\Delta\) in the comparison of the two reference labels; retaining the second assertion of \eqref{eq:calculation-265} is necessary. In the residue computation the bound at \(l\) and the error in replacing each \(z^2/(z-l)\) by \(z\) coincide:
\((2B-D_0)-q=(\Delta-c)+(D_0-q/2)=m-u+w/2>0 .\)
Expansion of \(1/P\) is legitimate at all the source roots since \(B>D_0\). The residues at the test roots count their multiplicities through \(d\log h\); roots lost when the degree drops give no contribution since the factor multiplying \(d\log h\) vanishes at infinity. Therefore the residue with the opposite sign cancels \eqref{eq:calculation-267}, including a repeated test root. It remains to construct the character \(\epsilon\) satisfying
\begin{equation}\label{eq:calculation-262}
\fitmath{.86\linewidth}{D(A)=\epsilon(g_A(\gamma)) .}
\end{equation}
The determinant term of \eqref{eq:calculation-257}
is essential to the cancellation. Once \eqref{eq:calculation-262}
holds, \eqref{calc:306v} and its reciprocal upper formula
use the relative centre \(\omega/\epsilon\).

\proofstep{2}{Weights and bounds over the auxiliary field}\hypertarget{proofstep:6792592}{}  We use the auxiliary odd tame field of Lemma~\ref{calcs:F3.3}, again using \(F\) for it during the calculation. We use the true restrictions and the lifted compact presentation. Put \(C=C_\nu\), and write \(f,f_z,f_v\) for the monics of \(\gamma,z,v\) in that section. Work in \(H\)-orders, with weight \(-B\) for \(Y_0\), and \(-m\) for \(C+sY_0\). In particular the \(H\)-orders here induce twice the ground orders. The estimates used repeatedly are
\begin{equation}\label{eq:calculation-263}
\fitmath{.86\linewidth}{\begin{aligned}
     &L_H=m-2j>2c,\quad 2\Delta=m-p_H,\quad
              \Delta+c=q/2,\qquad c<D_0/2,\quad c<p_H/2,\\
     &B-c=m-R,\qquad B-2c-\Delta=m-u+w/2>0.                       
 \end{aligned}}
\end{equation}
Indeed the strict margins in the first line are
\[
 L_H-2c=m-u,\qquad D_0-2c=m-u+w/2,\qquad p_H-2c=m-u+w .
\]
They are positive throughout \(2L<u<m\).
We use polynomials \(g(X)\) of degree at most two for which \(g(\gamma)\) has the minimum of the term orders at weight \(-m\). This permits the product of any two nonzero linear polynomials over \(F\). Allow arbitrary nonzero ground factors.

\proofstep{3}{Polynomial evaluation in matched affine bases}\hypertarget{proofstep:6793584}{}  Let \(I\) identify the affine bases at \(\gamma_0,C\). It is multiplicative to relative precision through \(c\), and \(\mathcal W=I\) there. Indeed the norm and trace comparison of \eqref{calc:296b} gives the first assertion with precision at least \(\min(L_H,2\lfloor m/4\rfloor+2)>c\). Explicitly the determinant supplies the trace on ground orders \(>m/4\) with the correction of height \(j\); the norm follows by twisting by lines through \(\lfloor m/4\rfloor\) and comparing their leading arguments. For the latter the norm pullback has height at most \(\max(\lfloor m/4\rfloor,2\lfloor m/4\rfloor-j)<B/2\). The correction of \eqref{eq:calculation-260} has relative order at least \(L_H/2>c\), by the adjoint estimate at both smaller and larger shifts. Here it is important to use the actual \(H\)-order \(m\) of the denominator when the ground shift has height at most \(d\).

Consequently \(g(\gamma_0)\) has the same order as \(g(\gamma)\), by their common leading square, and the right side of \eqref{eq:calculation-259} can be computed at
\begin{equation}\label{eq:calculation-264}
\fitmath{.86\linewidth}{P_g(Y_0)=g(C+sY_0).}
\end{equation}
More precisely take the reciprocal polynomial \(P_g(Y_0)/P_g(0)=\prod_a(1+Y_0x_a)\) in that formula. This follows from \eqref{eq:calculation-260} and the preceding precision for \(I\). One can also use the precision from weight \(B\) alone in \eqref{eq:calculation-259}, even at higher \(b\), since its proof uses only the lower bound \(b\ge B\). All coefficients of the normalized reciprocal polynomial have the required weights by the noncancellation condition. In applying the formula to arbitrary polynomials, use \eqref{eq:calculation-259} with those reciprocal roots.
A missing degree contributes a zero reciprocal, with the additive
summand at zero defined by \(\mathcal R(X)-1=O(X^2)\). The expression is multiplicative on products, by symmetry and the field labels. Multiply it by the inverse relative labels at \(g(\gamma_0),g(\gamma)\) of \eqref{eq:calculation-257}, denoting the result by \(\mathcal D(g)\). This is still multiplicative and is trivial on ground constants by the determinant. For actual test polynomials it equals \(D(A)\).

\proofstep{4}{The polynomial at the positive contact}\hypertarget{proofstep:6795801}{}  We need
\begin{equation}\label{eq:calculation-265}
\fitmath{.86\linewidth}{\begin{aligned}
     f(C+sY_0)&\equiv s^2f_z(Y_0)
              &&\text{through }c\text{ from weight }-2m,\\
     I(f(\gamma_0))&\equiv s^2Nz
              &&\text{relatively through }c\quad (p_H>d).
 \end{aligned}}
\end{equation}
For the trace in the first line use \(\det U=(\det T)_H/\nu^2\) on orders \(\ge B-\lfloor c\rfloor>d\) in \(H\). The norm of an increment has ground order \(>d\), its trace has order \(>d/2\), and this lattice is in both ordinary laws. This gives the required coefficient of \(Y_0\).

When \(p_H>d\), normalize \(\gamma_0\) against \(\gamma\) for the angular formula on orders \(>p_H/2\), as in Lemma~\ref{calc:255uu}, Lemma~\ref{calc:255uv}, with displacement \(2\Delta\). Vary \(R_1\) by \(R_\lambda\) for all lines of height \(\le c\). The variation of \(w_F(R_1T^\vee)\) is the inverse evaluation of \(\alpha_\lambda\) at \(f(\gamma_0)\) by \eqref{eq:calculation-89}, \eqref{eq:calculation-90}, since \(c<p_H/2\). The angular sum is unchanged. On \(H\) this is the scalar variation of \(U^\vee\) at the raw character, hence the inverse evaluation of \(\lambda\) at \(s^2Nz\), since \(c<D_0/2\). This proves the second line and the first constant coefficient. When \(p_H<d\) use the common ordinary polynomial; both sides of the constant comparison have gain \(>c\), since \(2\Delta>d\). In this case the second line will not be used. The leading quadratic coefficient in the first line agrees identically.

\proofstep{5}{Determinant transport at positive contact}\hypertarget{proofstep:6797365}{}  Write \(\alpha_\tau\) for the relative label of \(R_\tau\) against \(R_1\). At every unit \(a\) with increment of order \(\ge2\Delta\) one has
\begin{equation}\label{eq:calculation-266}
\fitmath{.86\linewidth}{\alpha_\tau(a)=\tau(Ia).}
\end{equation}
Factor off the ground component, where this follows by determinants. For \(1+\gamma_0/C'\) of order of increment \(k\ge2\Delta\), \(2h'=m+k\) for the height of \(C'\). We use the high scalar test at \(C'\) on \(R_1,R_\tau\). The Tate height is \(M=B+k\ge B+2\Delta>q\) and the correction to \(C+C'\) in the ordinary coefficient has relative order \(\ge M-h'=(L_H+k)/2>q/2\). Since \(h(\tau)\le q/2\), the strict Tate variation and the scalar resultant give \eqref{eq:calculation-266}. This argument is needed because \(\tau\) itself need not have height \(\le c\).

\proofstep{6}{Cancellation under division by \(f\)}\hypertarget{proofstep:6798226}{}  Take \(g_1(\gamma)=g_2(\gamma)\), with \(g_1-g_2=x f\) for \(x\in F\). Normalize their common evaluation to have order \(a\) in \(H\)-units; thus \(\ord_H x-2m\ge a\). We use \(P=P_{g_2}\) and in place of \(P_{g_1}\) use \(P+x s^2 f_z\), permissible by \eqref{eq:calculation-265} and Lemma~\ref{calcs:F3.3}. Put
\begin{equation*}
\fitmath{.987\linewidth}{h(Y_0)=1+x s^2 f_z(Y_0)/P(Y_0),\qquad
             E_1=f_v-f_z=-lY_0+Nv-Nz .}
\end{equation*}
Then \(h(z)=1\). The change of the two ground actions in \(\mathcal D\) is exactly \(\tau(h(0))^{-1}\). In fact the second reference at \(\gamma\) does not change. For the first apply \eqref{eq:calculation-266} to \(1+x f(\gamma_0)/g_2(\gamma_0)\). By the second line of \eqref{eq:calculation-265}, multiplicative affine transport and \eqref{eq:calculation-264}, the increment corresponds to \(h(0)-1\) up to order \(>2\Delta+c>q/2\). If \(p_H<d\) both increments are invisible since \(2\Delta>d\), using the common polynomial.

The field actions of \(Z\) in \eqref{eq:calculation-259} change by
\(\lambda_v(h(v))^{-1}\tau(h(l)).\)
Here we used \(h(z)=1\) and the trivial determinant of \(Z\) to remove the common normalization by \(h(0)\). Both \(h(v)-1\) and \(h(l)/h(0)-1\) have order \(\ge B-c\). For the former use \(f_z(v)=-E_1(v)\) and for the latter expand \(f_z/P\) at zero, with \(l\) of order \(\ge-q/2\). Thus \(\tau(h(l))=\tau(h(0))\) by \eqref{eq:calculation-263}, cancelling the first ground action exactly. The remaining ordinary phase is
\begin{equation}\label{eq:calculation-267}
\fitmath{.86\linewidth}{\Tr_v\left(v\,x s^2 E_1(v)/P(v)\right).}
\end{equation}
We give the reciprocal calculation which cancels \eqref{eq:calculation-267}. Set
\begin{equation*}
\fitmath{.987\linewidth}{A(Y_0)=Y_0\big(\mathcal R(-1/Y_0)-1\big)
          =Y_0\frac{Y_0E_1(Y_0)+l f_z(Y_0)}
                            {(Y_0-l)f_z(Y_0)} .}
\end{equation*}
The additive change in \eqref{eq:calculation-259} is the sum of residues of \(A\,d\log h\) at the test roots (the roots have sign \(-G\)). There is no residue at infinity since \(A=O(1/Y_0)\). All test roots are separated by weight from \(z,l\), since \(P\) has its constant term dominant at these orders and \(h\) is a unit there. Thus this change is the negative of the residues at \(z\), including its conjugate, and at \(l\). At \(l\) the residue has order at least \(2B-D_0-q=m-u+w/2>0\), from the pole factor \(l^2 f_v(l)/f_z(l)\) and \(h'/h\). A removable pole contributes zero. At \(z\) the sum is
\begin{equation*}
\fitmath{.987\linewidth}{\Tr_z\left(
                \frac{z^2}{z-l}\frac{x s^2 E_1(z)}{P(z)}\right).}
\end{equation*}
Replacing \(z^2/(z-l)\) by \(z\) costs strictly positive order. Indeed the initial bound is \(\Delta-c\) and the gain is \(D_0-q/2\), giving \(m-u+w/2\). The same gain permits replacing the trace at \(z\) by that at \(v\): expand \(1/P\) using the dominant constant and apply the integral power-sum difference bound of Lemma~\ref{calcs:F3.3} to the two quadratic monics. The bound for first powers follows from \(l\) itself. This proves cancellation of \eqref{eq:calculation-267}, with no simplicity assumption on the test roots. We obtain
\begin{equation}\label{eq:calculation-268}
\fitmath{.86\linewidth}{\mathcal D(g_1)=\mathcal D(g_2).}
\end{equation}
\proofstep{7}{The character on affine representatives}\hypertarget{proofstep:6801618}{}  Every element of \(E^\times\) has an affine representative. Evaluate \(\mathcal D\) there. The product of two affine representatives is admissible by parity and multiplicativity of valuations; \eqref{eq:calculation-268} replaces it by the affine remainder. Hence this rule gives a character, trivial on ground elements. It kills every principal increment of order \(>R\): on writing it in the affine basis, the normalized polynomial is then unchanged through \(c\) and the two reference labels kill that increment. This proves \eqref{eq:calculation-262} over the auxiliary field. On the original field the same identities for affine representatives and their products follow by the odd power and the two-primary argument of Proposition~\ref{calcs:F3.4}, using actual scalar tests for the affine factors. At an integral scalar the change from zero has order \(\ge m\) and the formula still applies. Actual quadratic tests descend in the same way, using the embedded coefficient and the affine remainder. The character is unique by the affine representatives. Finally \eqref{calc:258a} gives the stated scalar-centre convention, since \(D(\mu)=\omega(\gamma+C)w(Y\mu)/w(T\mu)^2\). This proves the character assertion, including the relation at the odd valuation, without determining the last character.
\end{proof}

\subsection{Bounds and cancellation of the two norms}

\begin{lemma}[The bound on the missing scalar character]\label{calcs:F3.7}\label{calc:255wo}
For the character of Proposition~\ref{calc:255wn}, with \(i=m/3\) at a primitive mark, one has
\begin{equation*}
\fitmath{.86\linewidth}{\epsilon(U_E^i)=1,\qquad \epsilon^2=1 .}
\end{equation*}
Thus all scalar, unequal and distinct-leading quadratic comparisons for \(2L<u<m\) hold in square. The signed obstruction in Proposition~\ref{calcs:F3.6} belongs exactly to the group left undetected in Proposition~\ref{calc:255wm}.
\end{lemma}
\begin{proof}
First take an induced mark \(T=\Ind_{P/F}\chi\). We may arrange residue size at least eight by a large odd prime unramified lift. Indeed the values on the embedded affine elements are the degree powers by the scalar formula, Lemma~\ref{calc:255ve} and the quadratic lift of Proposition~\ref{calc:255wl}. The quotient of the multiplicative group by ground elements and sufficiently high units is two-primary. Write \(B_P\) for a true raw midpoint of \(\chi\), and \(C_0\) for one of any other line of the same height on \(P\). Every element of order \(-m\) can be used by extending its ordinary unit law. Take the dual of the induction of this line as \(A\), writing \(g_A=X^2-pX+n\). Put \(p_\gamma=\Tr\gamma,\ n_\gamma=N\gamma\). Through relative \(E\)-precision \(R<d\) from weights \(-m,-2m\), respectively,
\(p=\Tr C_0+k_P,\qquad n=NC_0 ,\)
and similarly at \(\gamma,B_P\), with the same ordinary coefficient \(k_P\) of \(\kappa_P\). This is \eqref{calc:296b}, whose two midpoint comparisons require just \(3i\le m\) here. In the norm test through ground height \(\lfloor m/4\rfloor\), the pulled back height is at most \(\max(\lfloor m/4\rfloor,2\lfloor m/4\rfloor-i)<(m-i)/2\), as required. In the trace test the error has relative grade at least \(m-2\lfloor m/4\rfloor>R\).

For \(C_0/B_P\) of residue \(a\ne0,1\), the cell is \(v=0\) by the norm comparison. Here
\begin{equation}\label{eq:calculation-270}
\fitmath{.86\linewidth}{1=\epsilon\big((n-n_\gamma)+(p_\gamma-p)\gamma\big) .}
\end{equation}
Indeed Proposition~\ref{calc:255uo}, Proposition~\ref{calc:255ur} give the signed comparison, and the compact answer is the product of the two references by \eqref{calc:270b}, \eqref{calc:270e} since the relative test height is \(m>u\). The first term in \eqref{eq:calculation-270} has order \(-2m\) in \(E\); the second has relative grade at least \(i\), since \(P/F\) has different exponent \(i+1\).

If the last nontrivial unit grade \(k\) of \(\epsilon\) exceeds \(i\), it is odd by the ground restriction. Perturb \(C_0\) by \(x\in\pp_P^{-m+k-i}\). Its trace ranges over \(\pp_F^{(-m+k)/2}\) by the different, while the relative gain in \(NC_0\) is at least \(\min(k,2(k-i))>k-i\), using the trace on \(x/C_0\). Divide the arguments by their respective ground terms. Their quotient now ranges over the entire grade \(k\), since the change of the denominator in the trace term costs strictly more than \(k\). This contradicts \eqref{eq:calculation-270}.

\proofstep{1}{Correction at an even inducing break}\hypertarget{proofstep:6806054}{}  After the preceding step \(\epsilon\) kills \(U_E^{i+1}\). If \(i\) is even then the ground units \(U_F^{i/2}\) surject on \(U_E^i/U_E^{i+1}\), since \(E/F\) is totally ramified quadratic with unchanged residue field. The ground restriction therefore kills grade \(i\) as well. Since \(m\) is odd, \((-m+i)/2\) is not integral in this case and cannot be the exact order of the trace. In particular this handles the possible break \(i=2e_F\) without a trace endpoint.

For odd \(i\) use \(C_0=a B_P\) with a ground lift of the residue. The trace of \(B_P\) has exact order \((-m+i)/2\): the trace ideal drops on raising \(-m\) by one, and both residue spaces have dimension one. Hence the digit in \eqref{eq:calculation-270} after ground division is a fixed nonzero multiple of \(1/(1+a)\), by \((1-a)/(a^2-1)\) in the residue field. These digits span the additive residue field, proving the unit assertion also at \(i\). Now \(\gamma^2\in F^\times U_E^i\) by the trace bound, and \(2e_F\ge i\). Expanding the square of any affine representative, the two diagonal terms have different orders and the mixed term is negligible through grade \(i-1\). This proves the second assertion.

For a primitive mark use its cubic field of Proposition~\ref{calc:255vt}, Proposition~\ref{calc:255wc}. The scalar discrepancy on embedded affine arguments there is the cube of the ground discrepancy, including in the nonnormal case by the scalar power calculation in Corollary~\ref{calc:255wf}. The embedded \(U_E^i\) lies in grade at least the scaled \(i\). Thus both assertions descend. The square conclusions follow from Proposition~\ref{calcs:F3.6} and \eqref{calc:270b}, \eqref{calc:270e}. This does not determine any of the remaining odd grades below \(i\) or the valuation sign.
\end{proof}

\begin{lemma}[Normalization by the raw ordinary polynomial]\label{calcs:F3.8}\label{calc:255wp}
In the angular comparison setup below, use the raw ordinary polynomial of the induced test \(T'=\Ind(\chi\beta)\), with \(W=sw\). Its coefficients are
\[
p'=p+\Tr W,\qquad
n'=n+\Tr(\bar BW)+NW.
\]
This polynomial already gives the normalized test law on orders greater than \(R/2\), and
\[
f_{\gamma'}(\gamma)=\Tr(\bar BW)+NW-\gamma\Tr W.
\]
This holds for \(L\ge i,\ L\le R<m\) without a further
restriction on \(R/2\).
\end{lemma}
\begin{proof}
\proofstep{1}{The raw coefficients}\hypertarget{proofstep:6808566}{}
In the following calculation use a general induced quadratic \(T=\Ind_{P/F}\chi\) of odd Swan \(m\). Write \(i,L=m-2i,B,s,\gamma\) as in Lemma~\ref{calc:255uj}, \(p=\Tr\gamma,\ n=N\gamma\). Suppose
\begin{equation*}
\fitmath{.987\linewidth}{L\ge i,\qquad L\le R<m,
                     \qquad D=(L+R)/2 .}
\end{equation*}
Here \(R\) is just a bound. In particular it may be larger than \(m/2\). Let \(\beta\) have height \(\le D\), ordinary at \(w\) on orders \(>D/2\) for the normalized character, \(v_Pw\ge-D\). Write \(W=sw\). We use the true ordinary label of \(T'=\Ind(\chi\beta)\) at the polynomial with
\begin{equation}\label{eq:calculation-271}
\fitmath{.86\linewidth}{p'=p+\Tr W,\qquad
              n'=n+\Tr(\bar B W)+NW.}
\end{equation}
Thus the original higher errors of the two coefficients are retained. The claim is that \eqref{eq:calculation-196} already holds on orders \(>R/2\) with no further choice of the polynomial. In particular the evaluation needed in the angular formula is exactly
\begin{equation*}
\fitmath{.86\linewidth}{f_{\gamma'}(\gamma)
                =\Tr(\bar B W)+NW-\gamma\Tr W .}
\end{equation*}
This treats ordinary label changes and displacement of the ordinary field by one formula.

Fix \(T,\chi,B\) and the original ordinary presentation together.
For any \(w\) of order at least \(-D\) put \(b=\lfloor D/2\rfloor+1\).
The prescription \(1+x\mapsto\psi_P^\circ(wx)\) on \(U_P^b\)
is multiplicative since \(2b>D\). All its extensions are allowed,
and differ by characters through height \(b-1\). Conversely a
fixed \(\beta\) determines \(w\) modulo \(\pp_P^{1-b}\).
In particular the induced test label at the displayed polynomial
is the true one for this \(\beta\). Its determinant divided by
that of \(T\) is \(\beta|_{F^\times}\). A prescribed determinant
quotient is possible with this \(w\) precisely when it agrees
with the prescription on \(U_F^{\lceil b/2\rceil}\). Indeed the
two characters then give a character of \(F^\times U_P^b\)
which extends across the finite abelian quotient. These choices
can be made separately for every member of a finite list.

Indeed \(B+W\) is ordinary on the required strict half of height \(A=m-i>D\), so \eqref{eq:calculation-271} is allowed by the midpoint argument of Lemma~\ref{calcs:F1.21}. Write \(\Delta p=p'-p,\ \Delta n=n'-n\), \(\Lambda',\Lambda\) for the true labels. We have in doubled ground orders
\begin{equation*}
\fitmath{.987\linewidth}{v_P\Delta p\ge-D,\quad v_P\Delta n\ge-2m+(m-R),
          \quad v_P p,\ v_P p'\ge-m+i .}
\end{equation*}
For the second use \(D\ge L\) and the trace ideal. For a ground increment of order \(>R/2\) in these units the normalized quotient is trivial by the determinant and the ordinary law of \(\beta\).

Take an odd grade \(k>R/2\), an element \(C\) of height \(h=(m+k)/2\) and a scalar \(\mu\) with ordinary coefficient \(C\) above \(h/2\). Write \(p_C=B+C+a_C\) for the raw midpoint of \(\chi\mu_P\), where \(a_C\) is \eqref{eq:calculation-162} at \(M=A+k\). As in \eqref{eq:calculation-195}, now using the upper scalar formula and removing the determinant value at \(C\),
\begin{equation*}
\fitmath{.987\linewidth}{\frac{\Lambda'(1+\gamma'/C)}{\Lambda(1+\gamma/C)}
 =\beta((p_C+W)/C)\,(\chi\mu_P)(1+W/p_C)\psi_P(-W)
   \psi_F(\Delta p)\,
   \mu\!\left(\frac{N(\gamma+C)}{N(\gamma'+C)}\right).}
\end{equation*}

\proofstep{2}{The combined norm quotient}
Write
\[
 d_1=N(1+W/p_C)-1,\qquad
 d_2=N(\gamma'+C)/N(\gamma+C)-1.
\]
Here \(M=2h-i=A+k\) is the height of \(\chi\mu_P\).
On \(v_P x>M/2\) the trace has ground order at least
\((v_Px+i)/2>h/2\), and the norm has order \(v_Px>h/2\).
In the norm phase the cross trace of two such increments has
order \(>h\). Thus \eqref{eq:calculation-162} gives the stated
ordinary centre \(p_C\) by additive duality. For the translation
by \(W\) use \eqref{eq:calculation-151} with higher height \(M\)
and lower height at most \(D<A\). On the residual units the
lower character is already linear, also for even \(M\).
In particular this translation keeps the value at
\(1+W/p_C\), whether or not \(W/p_C\) lies above the
midpoint of \(M\).

The two occurrences of \(\mu\) combine into a single value.
We show that
\begin{equation}\label{eq:calculation-274}
 \mu\!\left(\frac{1+d_1}{1+d_2}\right)
           =\psi_F\big(C(d_1-d_2)\big).
\end{equation}
Use doubled ground orders throughout, so \(v_PC=-(m+k)\).
With \(a=\min(k,(L+k)/2)\), the orders of \(B/C,a_C/C,W/C\)
are at least \(k,(L+k)/2,(m-R)/2+k\), respectively.
In particular \(v_P(p_C/C-1)\ge a\). We have
\[
 \begin{aligned}
 Cd_1&=\Tr(CW/p_C)+CN(W/p_C),\\
 Cd_2&=\frac{\Delta p+\Delta n/C}{1+p/C+n/C^2}.
 \end{aligned}
\]
The two leading terms \(\Tr W=\Delta p\) cancel. By the
trace ideal the error in the first trace has order at least
\(-D+a\), and the norm term has order at least \(k-R\).
In the second line \(\Delta n/C\) has order at least \(k-R\)
and the denominator differs from one in order at least
\(\min(i+k,2k)\). Consequently
\[
 v_Pd_2\ge m+k-D,\qquad
 v_P\big(C(d_1-d_2)\big)\ge b:=\min(k-R,(k-R)/2).
\]
Indeed \(-D+a\ge k-R\) when \(k\le L\), and
\(-D+a=(k-R)/2\) otherwise. Since \(2k>R\) and \(m>R\),
\[
 m+k+b>(m+k)/2=h,\qquad m+k-D+b>0 .
\]
For \(k<R\) these inequalities reduce to \(m+3k>2R\)
and \(m+2k>D+R\). For \(k\ge R\) they are immediate.
Thus \((d_1-d_2)/(1+d_2)\) lies strictly above the scalar
midpoint in ground orders, and multiplication by \(C\) makes
the denominator correction invisible. This proves
\eqref{eq:calculation-274} even when the two increments
separately fail the midpoint condition.

\proofstep{3}{The normalized phase}
The ordinary laws of \(\beta,\chi\) apply since \(a>D/2\)
and \(v_P(W/p_C)\ge(m-R)/2+k>m/2\). Combining their phases
with \(-W\) and the trace term of \(Cd_1\) gives
\[
 W(B+a_C+W)/C-a_C W/p_C
\]
inside the trace. The remaining adjoint term has trivial phase
by \((L+k)/2+a>D\). In the norm term we may replace \(p_C\)
by \(C\), since
\[
 v_P\big(N(p_C/C)-1\big)\ge
 \min(2k,L+k,i+k,i+(L+k)/2)>R-k .
\]
For the last entry use \(i+(L+k)/2=(m+k)/2\).
Thus this part of the product is
\begin{equation}\label{eq:calculation-273}
 \psi_F\big((NW+\Tr(BW+W^2))/C\big).
\end{equation}
The remaining phase \(\Delta p-Cd_2\) equals
\((p\Delta p-\Delta n)/C\) modulo terms of positive order.
Indeed the discarded terms have orders at least
\[
 2k-D,\quad k+i-D+\min(i+k,2k),\quad
 k-R+\min(i+k,2k),
\]
all positive by \(2k>R\ge D\). The coefficient here is \(p\),
since the denominator in \(d_2\) is the original norm.

The normalization in Lemma~\ref{calcs:F1.21} subtracts
\(((p'+p)\Delta p-2\Delta n)/C\). Combining the numerators in \eqref{eq:calculation-273}
using \eqref{eq:calculation-271} gives the exact identity
\[
 \begin{aligned}
 &NW+\Tr(BW+W^2)+p\Delta p-\Delta n
            -(p'+p)\Delta p+2\Delta n\\
 &\qquad=(\Tr B)\Delta p+(\Delta p)^2-p'\Delta p
          =(\Tr B-p)\Delta p .
 \end{aligned}
\]
The square cancels before any valuation estimate on it is
needed. After division by \(C\) the last term has order at
least \(\min(L+k-D,m/2+k-D)>0\) by \eqref{calc:296b}.
Finally factor a general unit into the ground direction and the odd direction. The cross term of the normalizing additive phase is trivial since \(\Delta\Tr(\gamma^2)/C\) has doubled order at least \(k-R\) and the scalar increment has order \(>R/2\). This proves the claim.

\end{proof}

\begin{lemma}[Joint norm cancellation in the angular comparison]\label{calcs:F3.9}\label{calc:255wq}
In the setup of Lemma~\ref{calc:255wp}, assume \(L\ge i\) and \(L\le R<m\). For the two norm increments \(d_1,d_2\) in \eqref{eq:calculation-274} and a scalar character with ordinary centre \(C\), their combined argument satisfies
\[
\mu\!\left(\frac{1+d_1}{1+d_2}\right)=\psi_F(C(d_1-d_2)).
\]
The resulting arithmetic block comparison has the two actual angular arguments and the constant angular sum computed below, including when the relative ordinary field changes.
\end{lemma}
\begin{proof}
\proofstep{1}{Joint linearization of the norm quotient}\hypertarget{proofstep:6815538}{}
The scalar identity is \eqref{eq:calculation-274}. We apply
the full normalization of Lemma~\ref{calcs:F3.8} over the
inducing field. In that application the new bound on the
label may exceed half the new Swan conductor.

\proofstep{2}{The induced arithmetic block}\hypertarget{proofstep:6817302}{}  Work with Lemma~\ref{calc:255wk} after the auxiliary extension, taking an induced mark \(T=\Ind_P\chi\), in the original lower range. Write \(B_*=PH\), let \(i_*,j_*\) be the breaks over \(H,P\), respectively, and write \(s_H\) for the scale giving the conductor-one character of \(H\). The fields are distinct and the compositum totally ramified: otherwise \(T\kappa_H\) differs from \(T\) at most by an unramified twist, contrary to \(w>0\). We have
\begin{equation}\label{eq:calculation-275}
\fitmath{.86\linewidth}{U=\Ind_{B_*/H}\lambda_0,\qquad
 \lambda_0=\chi_{B_*}/\nu_{B_*},\qquad
 L_*=r-2i_*,\quad D_*=2D-j_*,\quad
 L_*\ge i_*,\quad L_*<q<r,\quad 2D_*=L_*+q.}
\end{equation}
Subscripts on lines denote norm lift. To check this, writing \(a_*=\Sw(\kappa_P\kappa_H)\), the breaks are \(i_*=i+a_*-j,\ j_*=j+a_*-i\). If \(j<i\) then \(i_*=2i-j,\ j_*=j,\ w=j\) by Mackey and \(j<L\), hence \(r\ge3i_*\). Otherwise \(i_*\le j\) and \eqref{calc:243a} applies. In all cases \(L_*=2L+w-2j_*\). The two changes over \(P\) in \(T\kappa_H\) have heights \(j_*\) and \(L\) if \(j_*<L\), both \(j_*\) if \(j_*>L\), and at most \(L\) at equality. Thus \(w=j_*\) in the first case, \(w=2j_*-L\) in the second, and \(w\le L\) at equality. Since \(w<R\), we have \(j_*<D,\ w-j_*<R-L\), proving \eqref{eq:calculation-275}.

For every positive inducing change \(\beta\) at \(P\) of height at most \(D\), write \(Q_\beta=\Ind_P(\chi\beta)\) and take \(z_P\) ordinary for \(\beta\) above \(D/2\), of order \(\ge-D\) at the scale \(s_P\). Then \(U_\beta=(Q_\beta)_H/\nu=\Ind_{B_*/H}(\lambda_0\beta_{B_*})\). Take a raw midpoint \(A_*\) of \(\lambda_0\) for the trace of \(\psi_H^\circ\), and put
\begin{equation}\label{eq:calculation-276}
\fitmath{.86\linewidth}{W_*=(s_Pz_P+d(z_P))/s_H,\qquad
     \psi_{B_*}(d(z_P)x)=\psi_P(s_Pz_P N_{B_*/P}x)
                       \quad(v_{B_*}x>D_*/2),}
\end{equation}
where both characters in \eqref{eq:calculation-276} are raw from \(F\). This adjoint exists: the cross term has \(P\)-order before multiplication by \(s_Pz_P\) strictly greater than \((D_*+j_*)/2=D\). Both the trace and norm of the increment reach orders \(>D/2\) in \(P\) since \(j_*<D\). Thus \(W_*\) is precisely a permitted raw coefficient of \(\beta_{B_*}\) at the trace of \(\psi_H^\circ\); the height bound is \(D_*\) by restriction. Here \(2i+j_*=2j+i_*\) gives the bound on the linear coefficient. The adjoint may be chosen with order at least \(-2i-j_*-\lfloor D\rfloor\), by triviality of the right side for \(v_{B_*}x>D\).

Allowing also height zero, the changes obtained on \(B_*\)
are exactly the characters through \(D_*\) trivial on the kernel
of \(N_{B_*/P}\). Indeed such a character descends to the norm
subgroup and extends to \(P^\times\). A height \(h>D\) of that
extension would give height \(2h-j_*>D_*\) on restriction.
Thus the raw coefficients in \eqref{eq:calculation-276} use just
the changes supplied by the inducing characters on \(P\).

Take \(f_z\) the monic of \(U\) at \(\psi_H^\circ\) as in Lemma~\ref{calcs:F3.3}. For \(U_\beta\) use
\begin{equation*}
\fitmath{.86\linewidth}{f_\beta(X)=f_z(X)-X\Tr_{B_*/H}W_*
                   +\Tr_{B_*/H}(\bar A_* W_*)+N_{B_*/H}W_*.}
\end{equation*}
The normalized label agrees with that of \(U\) from grade
\(q/2\) inclusive. Apply Lemma~\ref{calcs:F3.8} with
\(m,i,L,R,D\) replaced by \(r,i_*,L_*,q-1,\lfloor D_*\rfloor\). Indeed \(L_*\le q-1<r\), and \(q\) is even while
\(L_*\) is odd. Thus \((L_*+q-1)/2=\lfloor D_*\rfloor\).
The integral grades above \(D_*/2\) are those above
\(\lfloor D_*\rfloor/2\), and those above \((q-1)/2\)
start at \(q/2\).
In particular the angular calculation retains the middle
digit of the relative character. The monic displacement is at least \(r-q+1\).

Choose the monic \(f_v\) and label \(\Lambda_v\) of \(V\)
normalized against \(U\) on grades \(>q/2\), of displacement
\(r-q\). Put \(a_*=(r+1)/2\). If \(r-q<a_*\) use
\eqref{eq:calculation-196}. We give the adjustment in the common
ordinary group also for the test changes used below.

Write \(Z\) for the companion of the uniformizer \(z_0\),
\(G=\varpi_H^{-a_*}Z\), and let the ratio of the
second label to the first have height \(h<a_*\). Fix an
integer \(l>h/2\). The ratio is additive in the increment
from grade \(l\). For \(l\le h\) choose an affine
\(P\) of order \(v=r-h\) at \(z_0\) so that on these grades
the quotient at \(1+x\) is
\[
 \psi_H^\circ\bigl(\tr((G'-G)X)\bigr),\qquad
 Z'=Z+\varpi_H P(Z)e_{12},\quad
 G'=\varpi_H^{-a_*}Z',\quad X=x_0+x_1 Z .
\]
Here \(x=x_0+x_1 z_0\). Indeed the trace reads the
\(z_0\)-coefficient of \(P(z_0)x\) times
\(\varpi_H^{1-a_*}\). In the conductor-one pairing of
\eqref{calc:254b} the linearizer is
\(P(z_0)/(\varpi_H^{a_*-1}z_0)\), of order \(v-r=-h\).
If \(l>h\) no adjustment is needed.

The new polynomial is the old one minus \(\varpi_H P\).
As \(v\ge a_*\), the two ordinary groups agree by the
companion comparison. Read the second label in this same
representation at \(1+X'\), where \(X'=x_0+x_1Z'\).
The multiplier quotient contributes the trace of
\(G(X'-X)(1+X)^{-1}\). Subtracting the change of the
normalizing trace gives
\[
 -\tr((G'-G)X)
 -\tr((G'-G)(X'-X))
 -\tr\bigl(G(X'-X)X(1+X)^{-1}\bigr).
\]
The last two matrix grades are at least \(2v+l-r\) and
\(v+2l-r\), both positive. Thus precisely the initial
quotient is cancelled. For \(V\) use \(h=q,\ l=q/2+1\).
For a second test of distance \(h<q\) from \(U\) in the
common ordinary group use \(l=q/2\), giving displacement
at least \(r-q+1\), even if \(q<a_*\).
For \(a_*\le v<r\) the proof of
\eqref{eq:calculation-89}--\eqref{eq:calculation-90} at
\(v=a_*\) still applies. The multiplier difference is
ordinary throughout, the column replacement uses the same
\(e_{12}\), and \(v+2l>r\) above the middle grade. At the
middle grade itself retain the quadratic term as in
\eqref{eq:calculation-90}.

\proofstep{3}{The two arguments and the middle sum}
Write \(z_\beta\) for the coefficient of \(U_\beta\) and
\(\Lambda_\beta\) for its label. The displacement of \(f_v\)
from \(f_\beta\) is still \(r-q\), since \(f_\beta\) differs
from \(f_z\) only from grade \(r-q+1\) on. With the second
input dual, the two label factors of \eqref{eq:calculation-89}
are \(\Lambda_v(f_\beta(v))^{-1}\Lambda_\beta(f_v(z_\beta))\).
In the respective fields their arguments are
\[
 \begin{aligned}
 f_\beta(v)&=f_z(v)-v\Tr W_*+\Tr(\bar A_*W_*)+NW_*,\\
 f_v(z_\beta)&=(f_v-f_\beta)(z_\beta),
 \end{aligned}
\]
where the trace and norm are from \(B_*\) to \(H\).
This evaluation requires no identification of the fields
of \(z\) and \(z_\beta\).

Put \(t=q/2\) and use the same affine coordinates for the
middle digit \(x\) in \eqref{eq:calculation-90}. The normalized
value of the second character at this grade is unchanged by
step~2. In companion coordinates set
\(D_x=M_v(x_v)-M_z(x_z)\).
It has grade at least \(r-q+t\). Replacing \(z\) by
\(z_\beta\) changes \(M_z(x_z)\), and hence \(D_x\), in
grade at least \(r-q+1+t\), by the last-column bound.
The coefficient matrix itself changes in grade at least
\(-r+(r-q+1)\). Thus the change of the matrix product in
the trace of \eqref{eq:calculation-90} has grade at least
\[
             -r+(r-q+1)+2t=1 .
\]
Its trace has trivial additive phase. Every summand is
therefore the same as for \(U\), for each fixed first label.
This proves constancy of the middle sum as the second
polynomial and its ordinary field vary.
\end{proof}

\subsection{Variation of the minimizing field}

\begin{lemma}[Membership and variation at an induced block]\label{calcs:F3.10}\label{calc:255wr}
We use the induced block \(Y=\Ind_{H/F}(\nu V)\) of Lemma~\ref{calc:255wq}, with coefficient field \(K_v\) for \(V\). Every character \(\zeta\) of \(K_v^\times\) of height at most \(q/2\), including the middle digit, gives an actual irreducible \(Y_\zeta\) at the same marked minimum and of depth \(m/2\). With the normalized representatives below, every minimizing \(Q\) satisfies
\[
\frac{J_{Y_\zeta}(Q)/J_Y(Q)}{J_{Y_\zeta}(T)/J_Y(T)}
=\zeta(f_Q(v)/f_z(v))^{-1}.
\]
For each fixed \(\zeta\), the middle sums at \(Q,T\) coincide; their value may vary with \(\zeta\).
\end{lemma}
\begin{proof}
Use the induced block and normalized polynomials of
Lemma~\ref{calcs:F3.9} over the field of definition of
the block. We first check the slopes before comparing
the signed ratios. Write \(K_v=H[v]\), \(t=q/2\), and allow every character \(\zeta\) of \(K_v^\times\) of height \(\le t\), including the middle digit. Put
\begin{equation*}
\fitmath{.987\linewidth}{V_\zeta=(v,\Lambda_v\zeta),\qquad
 Y_\zeta=\Ind_{H/F}(\nu V_\zeta)}
\end{equation*}
using the true quadratic theorem.

\proofstep{1}{Irreducibility and normalization at the minimum}\hypertarget{proofstep:6822853}{}  The change of label is allowed since \(q<r\). The tensor \(VU^\vee\) is pure of slope \(s_0=(r+q)/4\), by the inducing calculation of Lemma~\ref{calc:255wa}. Both factors are scalar on a left neighborhood of this slope: above it they are projectively trivial and their three-dimensional adjoints cannot have a slope of strict denominator four. Since \(S_H(V,V_\zeta)\le r+t<4s_0\), the two first factors already agree on that scalar restriction, by the normal subgroup argument of Lemma~\ref{calcs:F2.24}. Thus \(V_\zeta U^\vee\) is pure of the same slope. Here \(s_0>j\): indeed \(7j\le 2m+w<2m+R\) and \(3R>m\) give \(4j<m+R\). Induction gives the same pure slope of strict denominator eight for \(Y_\zeta T^\vee\), so these are actual irreducible inputs at this minimum. The depth of \(Y_\zeta\) is \(m/2\) by \(h(\nu)=B>D_0\).

For any minimizing \(Q=T_\alpha\), let \(U_Q=Q_H/\nu\). Then
\(S_H(U,U_Q)=S_F(T,Q)+S_F(T\kappa_H,Q)-4j\le r+q-1.\)
Both tests in the sum have distance at most \(\lfloor R\rfloor\) by the common minimizing ball, and \(u\) is odd. The class \(U_Q\) has Swan \(r\) by Lemma~\ref{calcs:F2.24}. We use its normalized representative \(f_Q\) against \(U\) from grade \(t\), displaced by at least \(r-q+1\), with \(f_T=f_z\). This is \eqref{eq:calculation-196} when the displacement is below the ordinary cutoff; in the common group the direct adjustment at the end of Lemma~\ref{calcs:F3.9} applies, now on grades \(\ge t\) since the change has height \(<2t\). Keep the same normalized \(v\) throughout. The middle-sum argument in step~3 of
Lemma~\ref{calcs:F3.9} uses only the stated displacement
and normalized values. Apply it separately with first
labels \(\Lambda_v\zeta\) and \(\Lambda_v\).
Their middle sums cancel in the respective ratios at \(Q,T\).
The induction constants cancel, and the additive rescaling
factor in each comparison is determined by the same determinant
quotient \((\det V_\zeta/\det V)^2\), independently of the
second input. Only the first label action changes on dividing
the ratios, which gives
\begin{equation*}
\fitmath{.86\linewidth}{\frac{J_{Y_\zeta}(Q)/J_Y(Q)}{J_{Y_\zeta}(T)/J_Y(T)}
                    =\zeta(f_Q(v)/f_z(v))^{-1}.}
\end{equation*}
For each \(\zeta\) separately its middle sum is identical at \(Q,T\). Its value can change with \(\zeta\).

\emph{Simultaneous choices.}
Keep \(H,\nu,T,U\) and the normalized presentation of \(V\)
fixed. For each test \(Q\) choose its second monic once, before
varying \(\zeta\). In the lower range the tests are obtained by
multiplying the mark's label by all characters \(\eta\) through
\(\lfloor R\rfloor\) of its ordinary field \(E\).
For each \(X\) with \(v_E X>-R\) prescribe
\(\eta(1+x)=\psi_E^\circ(Xx)\) on \(v_E x>R/2\).
This is a character since products of two increments have order
greater than \(R\). Every extension is allowed, and all differ
by arbitrary changes through \(\lfloor R/2\rfloor\).
Thus at the same mark one can take a whole list of \(X\)'s and
all these changes for each, independently of \(\zeta\).
The determinant quotient of the test is \(\eta|_{F^\times}\).
For the tests induced from \(P\) one can use the monics just
calculated. Different normalized presentations of the same
\(U_Q\) give the same argument modulo \(U_{K_v}^{t+1}\).
Indeed two monics normalized as above differ, if at all, by
a companion change of weight
\(d\ge\max(a_*,r-q+1)\). The first bound follows from equality
of ordinary classes, the second from the two displacements from
\(U\). In the calculation of Lemma~\ref{calcs:F3.9} the errors
\(2d+t-r,\ d+2t-r\) are positive. Agreement from \(t\) therefore
makes the linearizer of order \(d-r\) trivial on grade \(t\)
and higher. Thus \(d\ge r+1-t\). Dividing the resulting difference
at \(v\) by \(f_z(v)\) gains at least \(d-(r-q)\ge t+1\).
This allows the same list of arguments for every first label.
By the determinant of induction,
\[
 \det V_\zeta/\det V=\zeta|_{H^\times},\qquad
 \det Y_\zeta/\det Y=\zeta|_{F^\times}.
\]
Thus a fixed determinant of \(Y\) allows precisely the changes
trivial on \(F^\times\). Without this constraint the determinant
quotients range over the characters through \(\lfloor t/4\rfloor\),
by \(F^\times\cap U_{K_v}^{t+1}=U_F^{\lfloor t/4\rfloor+1}\)
and character extension.

One may also prescribe the second polynomial before choosing
a new quadratic source. Over a base \(J\) let two ordinary
monics at odd Swan \(r\) have positive relative
displacement \(b\), and let \(1\le l\le(r+1)/2,\ b+2l>r\).
In the common affine coordinates prescribe equality of the
normalized laws from \(l\) as in \eqref{eq:calculation-196}.
Given the first label, this defines a character of \(U^l\)
in the second field. Indeed on multiplying two increments of
grades at least \(l\) the difference of their products has
grade at least \(b+2l\) in the affine coordinates, by reduction
by the two monics. The difference of the traces of the products
times the respective coefficients has doubled order at least
\(b+2l-r>0\). Hence the character law transfers, and the
ordinary restriction is unchanged in normalized form. All
extensions differ by characters through \(l-1\). The construction
works for a whole list with the first label fixed, and in
regular families the free digits of Lemma~\ref{calcs:F1.21}
allow the given extensions at the origin.

Under a finite tame extension \(J'/J\) of ramification index
\(e\), use embedded coefficients and the labels of
Proposition~\ref{prop:tamelabel}. The normalized agreement
persists at each positive grade \(n\) with
\(\lceil n/e\rceil\ge l,\ b+2n/e>r\).
To see this, write the norm of \(1+x\) as one plus the trace
of \(x\) and the terms of degrees at least two in its conjugates.
The increment of the norm starts at grade \(\lceil n/e\rceil\).
The linear terms have common affine coordinates and their
additive corrections agree with those upstairs by transitivity
of trace. A term of degree \(j\ge2\) has order at least
\(jn/e\) in the original quadratic units. Comparing the two
affine products gains \(b\), also after taking the trace with
the coefficient at cost \(r\). Thus the norm increments agree
in affine coordinates past grade \(r\), and the higher terms
give identical additive corrections. This applies above \(et\)
for \(V,U\) and from \(et\) inclusive for \(U_Q,U\).
The valuation sign cancels in a relative label. On an embedded
argument the norm lift gives the original value raised to
\([J':J]\). Over the larger field the construction also allows
fresh characters on all the indicated grades. These need not
be lifts. In particular the residue norm in a totally ramified
cubic is cubing and can annihilate an order-three character.
\end{proof}

\begin{proposition}[Quadratic tests at a prescribed distance]\label{calcs:F3.11}
Let \(T=\Ind_{P/F}\chi\) be an irreducible quadratic test of
odd Swan \(m\), where \(P/F\) has character \(\kappa\) and
break \(i>0\), and \(r_0=m-2i\ge i\).
For an integer \(0\le h<r_0+i\) put
\(\mathcal B_h(T)=\{A:S(T,A)\le m+h\}\), with \(A\)
running over irreducible quadratic tests up to isomorphism.

If \(h<r_0\), the tests in \(\mathcal B_h(T)\) are
\(\Ind_{P/F}(\chi\beta)\) with \(\Sw\beta\le h\), each
occurring once. If \(h=r_0+j\) with \(0\le j<i\), put
\(h_*=r_0+\lfloor j/2\rfloor\). For each quadratic \(\xi\)
of height at most \(j\), including the trivial character,
let \(P_\xi\) have character \(\kappa\xi\). There are reference
characters \(\theta_\xi\) such that
\begin{equation}\label{calc:306l}
 \mathcal B_h(T)=\coprod_{\xi^2=1,\,\Sw\xi\le j}
 \{\Ind_{P_\xi/F}(\theta_\xi\beta):\Sw\beta\le h_*\}.
\end{equation}
There are \(2|k_F|^{\lceil j/2\rceil}\) fields in this union.
Within each field take inducing characters modulo conjugation.
In particular, if \(j>0\) is odd, the tests at distance exactly
\(h\) come from the fields with \(\Sw\xi=j\).

If \(T\) minimizes the pair Swan for \(Y\) at \(2m+u\), take
\(h=\lfloor u/2\rfloor\) in the indicated range. Then
\(\mathcal B_h(T)\) is the whole minimizing locus by
\eqref{calc:249a}.
\end{proposition}
\begin{proof}
\proofstep{1}{Restriction to the marked field}\hypertarget{proofstep:6825677}{}
Put \(Q=|k_F|\). We determine the fields by restriction of Weil
representations. Every \(A\) in the ball has Swan \(m\), since
unequal slopes would give \(S(T,A)=2\max(m,\Sw A)\ge2m\).
For the counts fix the determinant value on a ground uniformizer.
In an inducing field the determinant quotient is the restriction
of the inducing change. For changes through an integer \(d\), a
full quotient on \(F^\times\) can be prescribed precisely through
height \(\lfloor d/2\rfloor\), by intersection with \(U^{d+1}\)
and character extension.

Suppose \(h<r_0\). If \(U=A|_{W_P}\chi^{-1}\) is irreducible,
its slope is at least \(r_0\), since
\(U^\sigma\simeq U(\chi/\chi^\sigma)\). This gives
\(S(T,A)=2i+\Sw_P U\ge m+r_0\), a contradiction.
Thus \(A\) is induced from \(P\).

For tests induced from \(P\), Mackey gives
\[
 S(T,\Ind_{P/F}(\chi\beta))
 =2i+\Sw\beta+\Sw\bigl(\beta\chi/\chi^\sigma\bigr),
\]
where \(\sigma\) is the involution of \(P/F\). The fixed ratio
has height \(r_0\) by \eqref{calc:241c}. For \(\Sw\beta\le h<r_0\)
the last term is \(r_0\), so the distance is exactly \(\Sw\beta\).
Conversely the two heights have sum at most \(r_0+h<2r_0\),
so one is at most \(h\) and we choose that conjugate.
All these inductions are irreducible and distinct. The conjugate
of an allowed character differs from \(\chi\) at height \(r_0\).
There are \(2(Q-1)Q^h\) choices of \(\beta\), including the
two choices on a uniformizer of \(P\) at each unit character.
This proves the first case.

\proofstep{2}{The possible inducing fields}
Let \(h=r_0+j\). We show that \(A\) admits a nontrivial quadratic
self-twist differing from \(\kappa\) by a character of height \(<i\).
First suppose \(A\) is induced, and choose its field of least
break \(k\). Then \(0<3k\le m\) by the restriction argument
before Proposition~\ref{calcs:D2.16}. Write \(\kappa'\) for
its character. Only \(\Sw(\kappa\kappa')=\max(i,k)\)
requires proof.

Set \(p=\max(i,k),\ d=\min(i,k)\). The compositum \(L\) is
totally ramified biquadratic with different exponent \(2p+d+3\).
Over the field of break \(p\) its break is \(d\), and over
the other field its break is \(2p-d\), by transitivity.
In a tie take the field for \(A\) first. Write \(\nu\)
for the inducing line on the first field and \(r=m-2p\ge p\)
for its conjugate ratio height. If \(r>d\), that ratio
pulls back to height \(2r-d\) on \(L\). For the involution
\(\tau\) over the second field, choose \(x\in U_L^{2r-d}\)
detecting the pulled back ratio. Then
\(x/\tau x\in U_L^{2r+2p-2d}\) detects the difference of
the two lifted lines, since the second is trivial there on
norm-one elements. Mackey and induction give
\[
 S(T,A)\ge 2p+d+2r+2p-2d=2m-d\ge2m-i,
\]
contrary to \(h<r_0+i\).

It remains that \(i=k=r=d=m/3\). The same argument excludes
height \(i\) for the pulled back ratio. Thus on the first
field the conjugate ratio agrees on \(U^i\) with the restriction
of \(\kappa\). Indeed the upper group at \(i\) maps onto
the quadratic group of \(L\) over that field, and its kernel
there is the upper group of \(L\) at \(i\), by Herbrand.
The quotient of the two characters has height \(<i\), so
descends uniquely with this bound. It is inverted by conjugation
and also invariant, hence descends to a character \(\xi\)
with \(\xi^2=1\). Now \(\kappa\xi\) interchanges the two
inducing lines of \(A\), giving the required self-twist.

For general \(A\), odd Swan gives irreducibility on
wild inertia as in Proposition~\ref{prop:tamelabel}.
The finite projective wild image is a nontrivial two-group.
A lift of a central involution spans a nonscalar line in
\(\End(A)\) stable under wild inertia. The action on this line
is quadratic by determinants and nontrivial by Schur's lemma.
There are only finitely many such invariant lines, each determined
by its character. Over a finite tame Galois extension fixing
them all, each gives a quadratic self-twist and thus induction
by the two eigenspaces. Apply the induced case there, scaling
\(m,i,h\) and the pair Swan by the ramification index \(e'\).
There is just one self-twist differing from the lifted
\(\kappa\) by height \(<e'i\). Indeed two would give a
nontrivial self-twist of smaller break, impossible since
their product restricts with unchanged height below \(e'i\)
and would have to interchange inducing lines of ratio height
\(e'r_0\ge e'i\) over the first twist's field.
The unique line is therefore stable over \(F\). A generator
has scalar square and two distinct eigenvalues, and its
eigenspaces are interchanged by irreducibility. This gives
induction over \(F\), reducing us to the case just proved.

\proofstep{3}{The norm obstruction and the count}
On \(P\) take the reference \(\chi\).
The sum of the two heights is at most \(2r_0+j\) precisely
for \(\Sw\beta\le h_*\), since above \(r_0\) both heights are
\(\Sw\beta\).

For the other unramified choice let \(P'\) have character
\(\kappa\) times the unramified quadratic character. We construct
the inducing line here without a quartic comparison.
The compositum is unramified quadratic over each field. The
pullback of \(\chi\) has conjugate ratio of height \(r_0\) for
the involution over \(P'\), by \eqref{calc:241c} and surjectivity
of the unramified norm on each unit group. On \(U^{r_0+1}\)
it therefore factors through this norm to \(P'\). Indeed Hilbert
90 on these units follows by writing a norm-one element as
\(x/\sigma x\), scaling \(x\) to a unit and lifting its invariant
residue modulo the \((r_0+1)\)-st power from \(P'\). On
\(U^{r_0}\) the conjugate ratio gives a norm-one element
obstructing factorization. Extend the descended character to
\((P')^\times\) as \(\theta_\xi\). The difference has height
\(r_0\), so the Mackey bound is
\(2i+2\max(r_0,\Sw\beta)\le m+h\), again giving \(h_*\).

For \(\xi\) of positive break \(b<i\), put \(L=PP_\xi\). This is totally ramified biquadratic, since its three quadratic characters have positive breaks \(i,i,b\). The abelian conductor-discriminant formula gives different exponent \(2i+b+3\). Transitivity of the different makes \(L/P\) and \(L/P_\xi\) both quadratic of break \(b\). Write \(\sigma\) for the involution over \(P_\xi\). For \(\chi_L=\chi\circ N_{L/P}\), the character \(\chi_L/\chi_L^\sigma\) has height \(2r_0-b\) by \eqref{calc:241c} and quadratic Herbrand restriction, since \(r_0>b\).

The restriction of \(\chi_L\) to \(U_L^{2r_0+1}\) factors through the norm to \(P_\xi\). Indeed a norm-one element there is \(t/\sigma t\) by Hilbert 90. For a uniformizer \(\pi_L\), an element \(t\) of odd valuation gives \(v_L(t/\sigma t-1)=b\): in the basis \(1,\pi_L\) its \(\pi_L\)-term has lower valuation and \(v_L(\pi_L-\sigma\pi_L)=b+1\). Thus \(t\) may be scaled by \(P_\xi^\times\) to be a unit. Writing it as \(a+d\pi_L\), its scalar term \(a\) is a unit and \(v_L(d\pi_L)\ge 2r_0+1-b\). Dividing by \(a\), the conjugate ratio of \(\chi_L\) is trivial on this \(t\). Conversely, take \(t\in U_L^{2r_0-b}\) on which that conjugate ratio is nontrivial. The break \(b\) gives \(t/\sigma t\in U_L^{2r_0}\), so the restriction to \(U_L^{2r_0}\) cannot factor through the norm. The character on the open norm subgroup from the first assertion extends to \(P_\xi^\times\); choose any extension \(\theta_\xi\). Its norm pullback differs from \(\chi_L\) by a character of exact height \(2r_0\), the smallest possible.

For any change \(\beta\) on \(P_\xi^\times\), the height of the new difference is exactly \(\max(2r_0,\Sw(\beta\circ N_{L/P_\xi}))\), including the equality case by the norm-one obstruction. Mackey gives a single induction of this character (up to inverse) from \(L\) for the tensor pair. Its Swan over \(F\) is \(2i+b\) plus that height, by the different above and absence of inertia invariants. In particular the least pair Swan with this field is \(m+r_0+b\). The bound defining \(\mathcal B_h(T)\) is \(m+r_0+j\), so \(b\le j\) is necessary. For \(b\le j\) quadratic Herbrand restriction gives exactly \(\Sw\beta\le h_*\): above \(b\) the lifted height is \(2\Sw\beta-b\), and heights at most \(b\) are all allowed. The reference has height \(r_0+i\), since \(\chi_L\) has height \(2(r_0+i)-b>2r_0\); every allowed change is strictly shallower. All these inductions are irreducible of Swan \(m\). Their conjugate inducing ratio has height exactly \(r_0\): on grade \(r_0\) the map \(1+t\mapsto(1+t)/(1+\sigma_\xi t)\) surjects onto grade \(r_0+i\) modulo its next grade, because \(r_0\) is odd and the uniformizer displacement has break \(i\). On grade \(r_0+1\) it is already trivial for the inducing character. Here \(\sigma_\xi\) denotes the involution of \(P_\xi/F\). This applies to the two original reference fields as well.

Distinct displayed fields give disjoint test classes. An induction from two of them would have the nontrivial self-twist \(\xi_1\xi_2\). Its restriction to either field is nontrivial since its height is \(\le j<i\) and it differs from that field's quadratic character. This restriction has height \(\le j\) and so cannot interchange the two inducing constituents, whose ratio has height \(r_0>j\).

Finally fix the value of the test determinant on one ground uniformizer, allowing every unit character. In any displayed field the number of inducing changes with this value is \(2(Q-1)Q^{h_*}\), by the valuation index two and the unit quotient through height \(h_*\). Dividing by the free conjugation involution gives \((Q-1)Q^{h_*}\) classes. The number of ground quadratic characters of height \(\le j\) is \(2Q^{\lceil j/2\rceil}\): modulo \(U_F^{j+1}\) tame units are squares and the square image on principal units has size \(Q^{\lfloor j/2\rfloor}\). For the latter assertion \(j<i\le2v_F(2)\), so a principal increment of order \(k\le\lfloor j/2\rfloor\) squares to exact grade \(2k\), while all deeper increments square into \(U_F^{j+1}\). There are two choices on the uniformizer. The product count is \(2(Q-1)Q^{r_0+j}\). This gives the count for each determinant value in
\eqref{calc:306l}. For odd \(j>0\), the value of \(h_*\)
is unchanged on replacing \(j\) by \(j-1\). Subtracting the
two disjoint unions leaves exactly the new fields.

The enumeration is over the field where the tests are taken.
Under tame extension of ramification index \(e\) the positive
breaks of the old fields and the positive distances scale by
\(e\). The enumeration at the new scale uses all quadratic
characters of the new base in the stated range. Even the two
original companion fields coincide after unramified extension
of even degree, whereas in odd residue degree they remain
companions.
\end{proof}

\begin{lemma}[The two residual block distances]\label{calcs:F3.12}\label{calc:255wx}
We use a least geometric self-twist in \eqref{calc:243a}, and suppose \(w<t\). There are only two possibilities:
\begin{equation}\label{eq:calculation-279}
\fitmath{.86\linewidth}{\begin{array}{lll}
 {\rm I}:&j=w\le i,&p_H=m-w,\quad p_H-R>R-w>t/2,\\
 {\rm II}:&j=i,\quad w<i,&u=2L+w,\quad t=L,\quad p_H-R=w/2 .
 \end{array}}
\end{equation}
\end{lemma}
\begin{proof}
\proofstep{1}{Dichotomy of inducing breaks}\hypertarget{proofstep:6834320}{}  The least inducing break of \(V\) after tame splitting is at least \(j\) by the last argument of \eqref{calc:243a}, so its compact trace weight is at least \(j\).
Here and in Lemma~\ref{calcs:F3.13} we use only the
rank-two trace calculation in Step~4 of the proof of
Proposition~\ref{calc:255wh}. Over \(H\), if the least
break is \(l\le r/3\), the raw trace has weight at least
\(l\), with equality for \(l<2e_H\). The determinant
correction and the ordinary ambiguity have weights at
least \(r-2l\) and \((r+1)/2\). Hence the compact
trace has weight at least \(l\), with equality when
\(l<\min(r/3,2e_H)\). This calculation uses no
comparison of the quartic inverses. Here \(w<t\) gives \(w<2R/3<L\), so \(w=j_*\) by the Mackey calculation following \eqref{eq:calculation-275}. Indeed \(j_* > L\) would give \(w>L\). For \(j<i\) we have \(j_*=j<L\). For \(j\ge i\), equality \(j_*=L\) would imply \(L\le 2j-i\), hence \(m\le 2j+i\) and \(r=2m-4j+w<2i+L\le 3j\), contrary to the least geometric break bound. For \(j>i\) we would have \(i_*=i,\ w=2j-i,\ r=2L+2i-w>3i\) by \(r\ge3j\). In fact \(i<2e_F\) since \(i<j\). Thus \(U\) has trace weight exactly \(i\), whereas \(r-q=2(L+i-R)>L\). This contradicts the displacement bound on the two traces. If \(j=i,\ w<i\) then \(i_*=w,\ r=2L+w>3w\). The trace weight of \(U\) is exactly \(w\) and that of \(V\) is larger. Since the displacement \(r-q\) is odd it is attained by the trace term, so \(r-q=w\). This proves \eqref{eq:calculation-279}, the other inequalities following from \(m>2R\).
\end{proof}

\subsection{A second presentation and simultaneous specialization}

\begin{lemma}[The punctured family from a trace digit]\label{calcs:F3.13}\label{calc:255wz}
In case II of Lemma~\ref{calc:255wx}, varying the leading trace-difference digit while fixing the other ordinary polynomial digits produces a punctured family of actual irreducible inputs. Away from the original specialization, the family has an inducing presentation over a quadratic field of break \(w\) satisfying the inequalities of case I. This constructs the family and its presentation; the signed specialization is supplied by Lemma~\ref{calc:255xb}.
\end{lemma}
\begin{proof}
In case II of Lemma~\ref{calc:255wx} we construct the punctured family and its inducing presentation.

Keep \(H,\nu,T\) fixed. Here \(j=i,\ r=u=2L+w,\ t=L,\ w=2(R-L)<i\). The trace weight of \(U\) is \(w\), while that of \(V\) is larger. Vary the leading trace difference between \(V\) and \(U\), multiplying this digit by an arbitrary nonzero residue parameter \(z'\), with the initial specialization at 1. Keep all other polynomial digits fixed. At every point the displacement from \(U\) is \(w\); take a label normalized above \(t\) against \(U\), possible by \eqref{eq:calculation-196} or the polar equality and character extension there. We use \(v\) for the varying coefficient. All the arguments on the right of the desired unit identities are independent of this choice of label.

\proofstep{1}{Inducing fields away from the special point}\hypertarget{proofstep:6836620}{} Suppose that \(z'\ne1\).  The varying quadratic has trace weight exactly \(w\).
Since \(w<i=j\le 2e_F\) and \(w<r/3\), the trace
calculation in Lemma~\ref{calcs:F3.12} gives least break \(w\). Work after odd tame splitting as needed. Its inducing quadratic over \(H\) is \(H H_0\) with \(H_0/F\) of break \(w\), since \(w<i\). Indeed norm lift is bijective on characters through \(w\) below the break by the strict height law and counting, also for residue and valuation since the norm has residue square and valuation degree one. The lift back is quadratic by injectivity.

These are actual inputs. The tensor with \(U^\vee\) has odd Swan \(r+2L\) by displacement. The inducing fields over \(H\) cannot agree, since then the two Mackey heights, if unequal, would both be at most the conjugate height \(r-2w=2L-w\), giving distance at most that height, and equal heights give even Swan. Write \(V'\) for the varied quadratic. By Mackey,
\(V'U^\vee\) is induced from a line over the compositum of
the two fields over \(H\), both of break \(w\). The last
upper break of the compositum is at most \(w\). The mean
slope of the tensor is
\[
 (r+2L)/4=L+w/4>i>w .
\]
Above \(w\) the ramification groups act through conjugate
lines, all with the same last break by normality. Since some
break exceeds \(w\), the tensor is pure. Its odd Swan forces
irreducibility by the denominator four. Induction across
\(H/F\) now gives a pure tensor of Swan \(2m+u\) and slope
of denominator eight. Thus \(Y'=\Ind_{H/F}(\nu V')\) is
irreducible, of depth \(m/2\) since \(m-i>r/2\).
The tensor remains irreducible on unramified restriction
by the same denominator, excluding an unramified self-twist
of \(Y'\). The odd value at \(T\) is minimizing by
\eqref{calc:249a}.

\proofstep{2}{Scalar removal after changing the inducing field}
Write \(V'=\Ind_{HH_0/H}\theta\). For \(K=H_0\) we have
\[
 Y'=\Ind_{K/F} A_K,\qquad
 A_K=\Ind_{HK/K}(\theta\,\nu_{HK}).
\]
Here the line is the one inducing \(\nu V'\), with its
full valuation action. To normalize \(A_K\) we first remove
a scalar from \(T_K\). We give the argument also for use
with the second field in Lemma~\ref{calcs:F3.14}.

Let \(a\) be the break of \(K/F\), and put \(M=PK\).
Write \(d,e\) for the breaks of \(M/K,M/P\), respectively.
For \(a=b<i\) we have \(d=2i-b,\ e=b\). For \(a=i\)
with product character of break \(0<b<i\), we have \(d=e=b\).
These follow by the different formula for the biquadratic
extension. In both cases \(e<L\), and for \(\tau\) over \(K\)
the ratio \(\chi_M/\chi_M^\tau\) has height
\(\ell=2L-e\) by restriction. Thus \(\chi_M\) on
\(U_M^{\ell+d+1}\) factors through \(N_{M/K}\).
Indeed a norm-one element there is \(x/\tau x\) with
\(x\in U_M^{\ell+1}\) after scalar division by the
uniformizer calculation of Proposition~\ref{calcs:F3.11}.
Conversely a detecting \(x\) at grade \(\ell\) gives a
norm-one element in \(U_M^{\ell+d}\) on which \(\chi_M\)
is nontrivial. Extend the factored character to a line
\(\nu_K\) on \(K^\times\). Then
\[
 \Sw_M(\chi_M/(\nu_K)_M)=\ell+d,\qquad
 \Sw_K\nu_K=m-a .
\]
For the second equality the original height \(2(m-i)-e\)
exceeds \(\ell+d\) by \(2i-d>0\), so the pullback of the
extension has that original height. Inverting the strict
quadratic restriction law gives the assertion.

Consequently \(T_K/\nu_K\) is irreducible of odd Swan
\(\ell+2d\). Whenever \(Y'=\Ind_{K/F}A_K\) is irreducible
with odd pair Swan at \(T\), \(A_K/\nu_K\) has this same
Swan. Indeed induction adds \(4a\) to the pair Swan over
\(K\), and unequal slopes there would give even Swan.
The common odd Swan makes both twists scalar-minimal.
For \(K=H_0\) take \(b=w\), giving \(r_0=2m-3w\).
The second block has \(w_0=w,\ t_0=t\) by Mackey since
\(w<i\). The proof in case I needs only this presentation
and the inequalities of I.
\end{proof}

\begin{lemma}[A second inducing presentation]\label{calcs:F3.14}\label{calc:255xa}
Assume \(2L<u<m\) and use a least geometric self-twist. Put \(B_0=u-2L\). Then either \(j=w\le i\) or case II of Lemma~\ref{calc:255wx} occurs. If \(j=w>B_0\), including the conjugate-kernel case, then after the permitted odd lifts \(Y\) is induced from a line on a biquadratic extension \(HH_1\), where \(H_1/F\) has break \(i\) and \(h(\kappa_{H_1}\kappa_P)=B_0\).
\end{lemma}
\begin{proof}
Put \(B_0=u-2L=2(R-L)\). Thus \(0<B_0<2i-L\le i\). For \(2L<u<m\) at a least geometric self-twist there are only
\(j=w\le i,\qquad\text{or case II of Lemma~\ref{calcs:F3.12}.}\)
Indeed the argument for \(j>i\) in Lemma~\ref{calc:255wx} when \(w<L\) did not need \(w<t\). If \(j>i,\ w\ge L\), Lemma~\ref{calc:255wq} gives \(w=4j-m,\ r=m,\ i_*=i\). Then \(i<r/3,\ i<2e_F\), and \(r-q=m-u+w>i\), contradicting the two trace weights as there. For \(j=i,\ w<i\), the same trace argument still gives \(w=B_0,\ t=L\).

Whenever \(j=w>B_0\), including the conjugate-kernel case, \(Y\) is induced from a line on a biquadratic extension \(H H_1\) after the permitted odd lifts. One can take \(H_1\) of break \(i\) with
\(h(\kappa_{H_1}\kappa_P)=B_0 .\)
We need only the field count and the new distance, before comparison of the two signed factors.

Here is the proof. Over \(H\), \(U\) is induced at break \(i_*=2i-w\) with conjugate height \(L_*=2L-w\), and its distance from \(V\) is \(q=L_*+B_0\). Apply Proposition~\ref{calcs:F3.11} over \(H\) with
\(r_0=L_*,\ i=i_*,\ j=B_0\). Here \(0<B_0<i_*\le L_*\).
As \(B_0\) is odd, the distance \(L_*+B_0\) puts \(V\) on a
field differing from \(PH/H\) by a character of exact height
\(B_0\). This change descends below \(w\) as in Lemma~\ref{calc:255wz}, giving \(H_1\).

Over \(H_1\) change the order of induction on the line
giving \(\nu V\). Apply step~(2) of Lemma~\ref{calcs:F3.13}
with \(K=H_1,\ a=i,\ b=B_0\). It gives the scalar of
height \(m-i\) and \(r_1=2L+B_0\). Thus \(w_1=B_0\)
by Mackey at \(P\), and \(t_1=L\). The induction of the line after scalar removal is from \(H H_1/H_1\) of break \(w\): for \(w=i\) use \(h(\kappa_H\kappa_P)=i>B_0\). Its trace weight is at least \(\min(w,r_1-2w)\ge B_0\) by the determinant (the inducing line has height \(r_1-w\) and the quadratic character height \(w\)). With higher weight this is exactly the special point of Lemma~\ref{calcs:F3.13}, which uses no minimality at the second self-twist once the inequalities hold. At equality the argument away from 1 there works directly, since the least break is then \(B_0\).

Put \(c_1=r_1-2w\), the conjugate height at this presentation,
and \(h^+=\min\{L,\lfloor(L+c_1)/2\rfloor\}\).
An inducing line change of height \(h\le h^+\) gives a quadratic distance at most
\(h+\max(h,r_1-2w)-(r_1-2w)\le L .\)
This is on the common ordinary group since \(L<r_1/2\). We now retain the original label at the special point.
\end{proof}

\begin{lemma}[Simultaneous signed specialization below the scalar Swan]\label{calcs:F3.15}\label{calc:255xb}
In the trace families of Proposition~\ref{calc:255xc} and Lemma~\ref{calc:255wz}, retain the actual original block label at the special point and the regular normalization specified below. If the generic arithmetic inputs admit compact realizations with the same determinant and all individual signed comparisons, then the special arithmetic input admits such a realization as well. It is the fixed-pair inverse at that point. The argument recovers the missing trace digit before identifying the specialized label.
\end{lemma}
\begin{proof}
\proofstep{1}{The trace digit}\hypertarget{proofstep:6842539}{}  The precision given by the two norm probes for \(p=\Tr_{J/E}g\) is insufficient. Indeed \(4D=2L+u\equiv1\bmod4\) requires \(u=4a+3\). With \(R=u/2,\ k=\lfloor R/2\rfloor=a\), the two norm probes give
\begin{equation*}
\fitmath{.987\linewidth}{v_E(\Delta p)\ge -u+k+1+\lfloor R\rfloor=-a-1,
                        \qquad -R/2=-a-3/4 .}
\end{equation*}
One digit can be missing. We recover it before identifying the special label. No constancy under arbitrary changes of a block label is used.

\proofstep{2}{Specializing generic compact realizations}\hypertarget{proofstep:6843073}{}  We use the family in Proposition~\ref{calc:255xc} with special point zero and the punctured family in Lemma~\ref{calc:255wz} with special point 1, retaining only the argument there up to the new presentation over \(H_0\). Keep the actual original \(V\)-label at the special point. Take the regular extension of Lemma~\ref{calc:255uu}, Lemma~\ref{calc:255wa} for the normalized law above \(q/2\). Indeed one may adjust any regular extension by a character through \(q/2\) with prescribed special value in the free character coordinates there. In the common ordinary group use the last-column adjustment at the end of Lemma~\ref{calc:255wq}, whose error has weight at least \(r-q+2(\lfloor q/2\rfloor+1)>r\).

Suppose the generic arithmetic inputs have actual compact realizations with the same determinant and all individual signed comparisons. This includes \(u<2L_k\) in Proposition~\ref{calcs:F3.16} by \eqref{calc:305k}. We prove existence at the special point and identify the realization there with the fixed-pair inverse. Choose the ramification indices first by Lemmas~\ref{calcs:F1.30} and~\ref{calcs:F2.1}. At each scale fix a bound on ground test depths containing the lifts of the requested tests and the entire minimizing ball of depth \(m/2\). For identification
include the following tests at the special point. Work at a scale
with \(4D=2L+u\ge9\). Over \(P\) multiply \(\chi\) by every
character of height at most
\[
 b_0=\lfloor D\rfloor+1
     =m-i-\lfloor(2m-u)/4\rfloor<m-i .
\]
Indeed \(4D<2m\) and \(2m-u>m\ge5\) in this range.
The line therefore retains height \(m-i>i\). The upper index
above \(i\) changes by \(x\mapsto 2x-i\) on restriction to \(P\),
so each induction has depth exactly \(m/2\) and is irreducible
since this depth is nonintegral. Over \(P'\) include the single
companion mark of the same depth.
Only then enlarge the residue degree. At each generic parameter we use one compact realization for all the tests within the chosen bounds. Normalize the tame parts of \(\det T,\det Y\) separately to be trivial. Twisting \(Y\) moves the tests by the inverse twist in the tensor convention, and the marking uses the same pair of fields by Proposition~\ref{calc:255vy}, Proposition~\ref{calc:255ut}. Changing \(T\) by a tame twist also preserves the pair and the ball. Squaring and fourth power are bijective on residue characters. Normalize the tame part of \(\nu\) by absorbing a character in \(V\). The residual quadratic labels then have trivial residue actions by their determinants and can retain these normalizations throughout.

We first check the distances in the two families. In the first family \(j=w<i,\ p_H=m-w>R\). In the second \(j=i,\ w=u-2L<i,\ p_H=L+w>R=L+w/2\). In both \(w<R,\ B=m-j>r/2,\ r=2m-4j+w,\ q=u-w\). At \(h<R\) the two ground distances give at most \(h+\max(h,w)-w<q\) after restriction and removal of \(\nu\), so distance from \(V\) stays \(q\) with the same leading displacement throughout the minimizing ball. The probes \(R_\lambda\) have distance \(p_H\) from every member. Thus the calculations of Lemma~\ref{calcs:F2.24} apply even when the generic ground tensor is reducible, since only quadratic distances are used here. In the punctured family scale the middle summation variable by the inverse square root of the parameter to fix its polar form and translate the additive difference by the polar dual vector. The two moving leading column digits have trivial residue actions. This gives a regular ratio also for the absolute marked value. The response to a free tame test label at the mark is evaluation at an invertible Laurent monomial. Indeed such a label comes from a ground tame twist by residue squaring. Over \(H\) it acts through a norm on the second label at the leading column argument, with the fixed additive rescaling. The leading term there is the displacement times a fixed nonzero factor (use the ordinary Tate argument below the ordinary cutoff). This gives the same tame response throughout the ball.

\proofstep{3}{Recovering a compact candidate along the line}\hypertarget{proofstep:6846325}{}  Work in the ordinary field \(E\) of the mark with generator \(\gamma\) and conductor-one character \(\psi_E^\circ\) of \eqref{calc:269b}, suppressing the parameter. Write \(J=E[g]\), \(g^2-pg+n=0\) for the desired relative coefficient. First recover the relative centre \(\Omega\). Generically \eqref{calc:258a}, \eqref{calc:269b} give
\begin{equation*}
\fitmath{.987\linewidth}{\Omega|_{F^\times}=\det Y/(\det T)^2,\qquad
 \Omega(\gamma+C)=w_F(T\mu)^2/w_F(Y\mu)}
\end{equation*}
for a low scalar \(\mu\) at its ordinary coefficient \(C\), including \(\mu=1,\ C=0\). Factor a principal unit into a ground unit and \(1+C/\gamma\), \(v_F C>-m/2\), in the affine basis. Integral \(C\) is invisible. Prescribe \(C\) on grades \(>m/4\) and choose extensions of \(\mu\) regularly with height \(\le\lfloor m/2\rfloor\). A true midpoint differs at \(\gamma\) only in relative grade \(\ge m-2\lfloor m/4\rfloor>R\), invisible since the relative determinant kills \(U_E^{\lfloor R\rfloor+1}\). We use the low standard of \(T\), and on \(H\) the high standard of \(V\) against \(\nu\mu_H\), whose height is \(B\) with fixed leading digit since \(\max(h(\mu),2h(\mu)-j)<B\). Thus the prescriptions are regular by the ordinary scalar and middle translation calculations of Lemma~\ref{calcs:F2.24}.

Read \(p\) from this centre. For \(x\in\pp_E^{k+1}\), \(2(k+1)>R\), the ordinary field law is
\(\Omega(1+x)=\psi_E^\circ(px).\)
Triangular additive duality recovers \(p\bmod\pp_E^{-k}\), exactly \(v_E(\Delta p)>-R/2\), including the missing digit. For \(n\) use only the mark. Vary its compact label by every \(\beta\) through height \(k\). By \eqref{eq:calculation-180} with \(X=0\) the measured quotient is \(\beta(\gamma^2 n)\). The valuation is fixed, the leading digit follows from the tame response above, and principal changes give \(n\) through relative order \(k\) inclusive. This suffices since \(k+1>R/2\). Extraction of both coefficients is regular by \eqref{eq:calculation-248}. Strip successive trace digits by free last increments, and in the multiplicative case divide out earlier digits before each pairing. Only the generic identities are needed. The bounded Frobenius-orbit expressions so obtained define the digits at the special point too. Fill higher digits by zero. This gives an actual totally ramified quadratic algebra everywhere by \(v_E n=-u\) odd and \(v_Ep>-R\). Generically it is a valid presentation by the ordinary companion identification of Proposition~\ref{calcs:F1.20}.

A principal unit in \(J\) has a unique expression \(a(1-X/g)\), \(a\in U_E^1,\ v_E X>-R\), by parity. For \(Q=T_\eta\) with \(\eta\) ordinary at \(X\) above \(R/2\) prescribe
\begin{equation}\label{eq:calculation-280}
\fitmath{.86\linewidth}{\mathcal{L}\big(a(1-X/g)\big)=
 \Omega(a)\,\psi_E^\circ(-2X)\,
       \eta\big(\gamma^2(n-pX+X^2)\big)\,J_Y(T)/J_Y(Q).}
\end{equation}
Here \(J_Y(Q)=w_F(YQ^\vee)\). The same prescription works when the height of \(\eta\) drops. Indeed on the radical of grade \(a_0=\lfloor R\rfloor+1\) of the period-two chain over \(E\), an increment \(Z\) satisfies
\[
 v_E(\tr Z)\ge\lceil a_0/2\rceil=k+1,\qquad v_E(\det Z)\ge a_0>R .
\]
Thus \(\eta(\det(1+Z))=\psi_E^\circ(X\tr Z)\) for every extension of the prescribed law. This is the scalar linearization used in \eqref{eq:calculation-180}. Since \(v_Ep,v_EX>-R\), the leading term of \(n-pX+X^2\) is that of \(n\), even at \(X=0\). Retain the actual digits of \(X\) needed in the evaluations. Take a regular extension with trivial tame and valuation parts and test independence by allowing every additional principal change through height \(k\). The argument of \(\eta\) has the same leading digit as at the mark, so the tame actions cancel by the response just computed, and the unramified powers by the conductors. This expression is regular and generically is precisely \eqref{eq:calculation-180}. Give the label its residue action from \(\Omega\) and its value on \(\gamma g\) from \eqref{calc:267a} at the mark, using the signed root and trace phase. These fix the valuation action without extracting roots, since \(v_J(\gamma g)=-(2m+u)\) is odd and \(v_J(\varpi_F)=4\). We use a fixed Bézout expression for a uniformizer. In checking the valuation relations any varying leading residue acts trivially by the normalization above.

Test the character laws, restriction to \(E^\times\) including the valuation, the prescribed ordinary character on \(U_J^{\lfloor R\rfloor+1}\), and every marked and minimizing equation. These are regular trace identities at bounded precision. Multiplication, inversion and affine factorization use the two monic equations with opposite basis parities. Divisions of unit digits use only invertible leading coefficients. All identities hold generically, hence at the specialization by the cofinite trace argument of Lemma~\ref{calcs:F1.21}, Lemma~\ref{calcs:F2.24}, also on the punctured line. Fixed constants are retained by applying the constant-phase criterion to the quotient by the expression at the special point. Consequently there is an actual relative odd type at the special point with this label and centre, and hence an actual compact quartic by \eqref{calc:269b}. The determinant is correct by \eqref{calc:258a}. At this stage it is a candidate.

\proofstep{4}{Compact regularity at fixed contact}\hypertarget{proofstep:6863500}{}  Consider a nonminimizing test \(Q\) with
\(R<h=S_F(T,Q)-m<m\). For the moment we verify regularity
of the two expressions separately. We use the relative polynomial
and candidate label \(\Lambda\) just constructed in both the
fixed-mark and moving-mark families. At a generic split point
the input comes from \eqref{calc:305k}. On principal units its values are given by \eqref{eq:calculation-280}; on \(E^\times\) they are given by \(\Omega\). Thus we have regular evaluations in moving bases, without choosing a family of inverses. The expression \eqref{eq:calculation-280} uses a principal unit \(a(1-X/g)\) at its actual precision, with \(v_E X>-R\). In particular we can use it for an argument \(1-g/C\), \(v_E C=-h\), by factoring off \(1-p/C\) and taking \(X=-n/(C-p)\). Indeed \(g^2-pg+n=0\) gives
\[
 1-g/C=(1-p/C)(1-X/g).
\]
As \(v_Ep\ge-\lfloor R\rfloor\) and \(v_En=-u\), we have
\(v_E(C-p)=-h\) and \(v_EX=h-u>-R\). This is the precise
domain of the recovered label.

In the family with mark fixed, keep \(Q\) fixed. In the family of Proposition~\ref{calcs:F3.16}, if \(h\ge p_H\) keep \(Q\) fixed too: the mark displacement is strictly deeper than \(m-h\), preserving the distance and leading digit. If \(h<p_H\), transport \(Q\) at fixed distance from the moving mark. For \(h<(m+1)/2\) use a compact label change with the given leading digit, extending regularly as in Lemma~\ref{calc:255uu}. For larger \(h\) keep the normalized polynomial difference fixed and extend the label regularly, specializing to the given test at zero. In all cases the true quadratic pair at the mark has regular ratio by Lemma~\ref{calc:255wa}.

Divide the compact value by the square of that pair. In the common group use \eqref{calc:267a}, \eqref{calc:268b}; otherwise use \eqref{calc:270a}, \eqref{calc:270b}. The result in both instances is precisely the one-test expression of \eqref{eq:calculation-181}, namely, with the corresponding sign convention for \(C,\alpha\),
\begin{equation*}
\fitmath{.987\linewidth}{\frac{\psi_E^\circ(p)\,\alpha(1-p/C+n/C^2)}
               {\Omega(-\gamma C)\,\Lambda(1-g/C)} .}
\end{equation*}
Here \(C\) is ordinary for the compact change of height \(h\), or its normalized displacement analogue. In the latter case normalize above \(h/2\) by \eqref{eq:calculation-196}; the quotient on the common multipliers is regular there and on its defining intersection, since the multiplier correction is ordinary. In detail on that intersection the two multipliers differ by a matrix of grade at least \((m+1)/2\); its action is the prescribed trace. The normalization makes the signed displacement divided by the fixed last-column denominator an ordinary coefficient, by Lemma~\ref{calc:255uv} following \eqref{eq:calculation-90}. The argument of \(\alpha\) is in the intersection by \eqref{calc:270a}, so no choice of extension off it is needed. The orders and leading digits of the nonprincipal arguments are fixed. A scalar element of \(E^\times\) is evaluated by removing a ground power and, for odd order, \(\gamma\), followed by its residue and principal parts. Thus the scalar evaluations of step~3 apply. This proves regularity of the compact ratios including the case of a fixed \(Q\) and moving mark.

\proofstep{5}{Arithmetic regularity at fixed contact}\hypertarget{proofstep:6866745}{}  In either presentation use the letters \(j,w,p_H,r\) of Lemma~\ref{calc:255wk} for that presentation, in particular also when \(j=i,\ w=B_0\). Write \(D_0=r/2\), and put \(U_Q=Q_H/\nu\).
The conductor formula for induction gives
\[
 \begin{aligned}
 \Sw_H U_Q&=S_F(Q,R_1)-2j,\\
 S_H(V,U_Q)&=2m+2h-4j=2r+2(h-p_H),\\
 r&=2p_H-w,\qquad r-2(m-2j)=w>0 .
 \end{aligned}
\]
These equalities determine which quadratic calculation to use.
If \(Q_H\) is split and the constituents of \(U_Q\) have
unequal heights, both heights are at most \(m-2j<D_0\).
Indeed the constituents before division by \(\nu\) are conjugate,
and the quotient of \(\nu\) by its conjugate has height \(m-2j\).
Above this height conjugation preserves the height after division.

For \(h<p_H\) the distance from \(Q\) to each \(R_\lambda\),
\(h(\lambda)<D_0\), remains \(p_H\) by the strict triangle
rule. Hence \(\Sw_H U_Q=r\). This odd Swan excludes a split
input, since equal line heights give even Swan and unequal ones
give Swan below \(r\). The recovery argument of
\eqref{eq:calculation-248} gives a regular family. Its distance
from \(V\) is
\[
 S_H(V,U_Q)-r=2h-w,\qquad 0<2h-w<2p_H-w=r,
\]
so the signed calculation in Lemma~\ref{calcs:F2.24} applies.

For \(h\ge p_H\) the input \(U_Q\) is fixed. When \(h>p_H\),
\(S_F(Q,R_1)=m+h\), so \(\Sw_H U_Q=r+h-p_H>r\).
When \(h=p_H\), we have only \(S_F(Q,R_1)\le m+p_H\),
and hence \(\Sw_H U_Q\le r\). If the two full depths agree
at this boundary, \(S_H(V,U_Q)=2r\) forces distinct leading
squares. The unsquared quadratic formula after \eqref{calc:270d}
then has a single cell. Both column arguments have fixed orders
and leading digits because the leading norm of \(V\) is fixed
and there is no leading cancellation. Their varying parts have
regular character evaluations. For strict unequal depths use the ordinary quadratic or line resultants as in \eqref{eq:calculation-178}, \eqref{eq:calculation-179} and \eqref{eq:calculation-259} before taking the virtual product. The dominating coefficient fixes the valuation and leading digit of each argument, and all increments to which the other character is applied are principal. This works also for a fixed scalar shift dominating the smaller core, by the shifted formula in Proposition~\ref{calcs:F1.15}, and for a fixed unramified induction by evaluating its lines after unramified restriction. In particular there is no need to solve a changing inducing-field problem at \(h=p_H\). The induction constants are fixed within each family. This proves regularity of the arithmetic signed ratios on \eqref{eq:calculation-282}.

\proofstep{6}{Identifying the candidate by nonminimizing tests}\hypertarget{proofstep:6851158}{}  For \(R<h<m\) the regularity of the two sides is
now established by steps~4 and~5, independently of equality
at the exceptional parameter. For scalars, distinct leading quadratic tests and unequal depths use the product for \(T,T_\Omega\) by \eqref{calc:258a}, \eqref{calc:275a} and the distinct-leading formula. This is regular by the quadratic formulas at fixed leading digits, since the references have the same coefficient and the varying label quotient is the recovered centre. On \(H\) a fixed scalar or quadratic test, after restriction and removal of \(\nu\), has depth at least \(B>r/2\) in each constituent. For a smaller depth this follows from \(h(\nu)=B\), for a larger one from restriction above \(j\), and for a distinct leading quadratic of depth \(m/2\) from \(S_F(Q,R_1)=2m\), since each slope is at most \(B\) and their sum is \(2m-2j\). Apply the unequal-depth formulas of step~5 with the dominating argument fixed. Thus the signed identities specialize through any prescribed bounded test depth. At each fixed cutoff the number of retained digits is
bounded. In the moving family the inverted leading digits are
constant, and in the punctured family they are units times powers
of the nonzero parameter, after clearing inverse Frobenius.
The remaining inversions expand to finite precision around
these digits. Thus the exponents of the trace polynomials,
respectively Laurent polynomials, are bounded at that cutoff.
Normalize by a generic value to cancel any constant multiplier.
Lemma~\ref{lem:bounded-diff} now applies, at \(0\) in the
moving family and at \(1\) in the punctured family. At fixed ground bounds the possible contact orders and the conductors after restriction and removal of \(\nu\) form finite sets. In particular at \(h=p_H\) we use the actual conductor of the fixed \(U_Q\) of step~5. The bound in Lemma~\ref{lem:bounded-diff}(2) depends on the precision, the exponents and the number of exceptional parameters, independently of the test digits. A single residue degree therefore suffices for all these applications. Each test uses the same \(\Omega,p,n,\mathcal L\) recovered in step~3 from scalars and the minimizing ball.

For identification compare the given \(Y\) with the arithmetic
output \(Y_1\) of Proposition~\ref{calc:255ur} for the constructed
compact candidate. They have the same determinant and the same
individual signed comparisons on the tests of step~2.
On \(P\) restrict both and divide by \(\chi\). The two resulting
irreducible quartics have the same determinant and odd Swan
\(4D\) by \eqref{calc:253c}. By the projection formula their
scalar factors agree through height \(b_0\), since the induction
constants are identical and the change to a conductor-one
character uses the common determinant. The bounded form proved
in Proposition~\ref{calc:255bm} gives equality over \(P\) in
the enlarged residue field. The intertwining line leaves only a
possible twist by \(\kappa_P\). On \(P'\) this twist is unramified
quadratic, so at the companion it changes the sign by
\((-1)^{4D}=-1\) by \eqref{calc:253c}. The companion comparison
excludes it. This identifies the fixed-pair inverse by
Proposition~\ref{calcs:F1.20}. The comparison at this stage is over the field of the actual
inducing presentation. For any fixed test there, take two towers
as in Lemmas~\ref{calcs:F1.30} and~\ref{calcs:F2.1}, fixing the
scale before enlarging the residue field in each. Thus the
identified inverses are the genuine lifts. The two relatively
prime powers of the discrepancy are one, by the norm and
power calculation in Proposition~\ref{calcs:F1.15} and
Lemma~\ref{calcs:F5.3}. For a displaced test use the intersection
character there, as detailed in the descent step of
Proposition~\ref{calcs:F3.17}. This uses only that computation
of powers, independently of whether the tests at the new scale
have been proved to agree. Descent through preliminary cubic
fields is separate.

For the induction reduce to \(j=w\le B_0=u-2L<i\) as follows. By Lemma~\ref{calcs:F3.14} the alternatives for the
least geometric self-twist are \(j=w\le i\) and \(j=i,\ w=B_0\).
When \(j=w>B_0\) use only the field count and second presentation of Lemma~\ref{calc:255xa}, giving again \(j=i,\ w=B_0\) in that presentation. The trace digit argument of Lemma~\ref{calcs:F3.13} reduces this to \(j=w=B_0\) directly at equal trace weight, and by the punctured family otherwise. The slope bound there is \((4L+B_0)/4>i\). The same reduction applies at the new break in Proposition~\ref{calcs:F3.16}. This proves the requisite implication for the entire table. The reduction concerns actual inducing presentations.
Here \(3j\le 3i\le m<\delta\).
\end{proof}

\subsection{Absolute signs and nonminimizing tests}

\begin{proposition}[Absolute signs from the trace of the minimizing test]\label{calcs:F3.16}\label{calc:255xc}
For \(m>4e_F\) and \(2L<u<m\), including primitive marks with \(L=m/3\), the arithmetic character \(\Omega\) of Lemma~\ref{calc:255xb} equals \(\omega_\rho\) on \(E^\times\). Every minimizing quadratic test has its individual signed comparison. The scalar, unequal-depth and distinct-leading comparisons are therefore signed, and the marked maps in this range are independent of the minimizing fields.
\end{proposition}
\begin{proof}
\proofstep{1}{Centres and signed minimizing factors}\hypertarget{proofstep:6855296}{}  We prove the signed identities simultaneously, first for
induced marks. The induction assertion includes the positive nonminimizing contacts of Proposition~\ref{calcs:F3.17}. Its descent calculation in step~2 there concerns powers of the discrepancy and requires no equality at the current index. The candidate of Lemma~\ref{calcs:F3.15} is
recovered before its special value is identified with the
fixed-pair inverse. This identification gives
\(\Omega=\omega_\rho\) and \(J_Y(Q)=J_\Pi(Q)\) on the
minimizing ball. Since the arithmetic centre in
Proposition~\ref{calcs:F3.6} is \(\omega_\rho/\epsilon\),
it then follows that \(\epsilon=1\) on \(E^\times\).
The same proposition gives the scalar, unequal-depth and
distinct-leading comparisons. Uniqueness on the two fields
of each mark, Proposition~\ref{calc:255ut}, gives
independence of the choice of mark.

\emph{The preliminary fields.}
We give the degree argument also for later use in the strict
case above the scalar Swan. Suppose the mark is induced from
\(P\) and let \(j\) be the least geometric self-twist break.
First take \(w=j<i\), \(3j<\delta\).
On the field \(H\) of such a twist, the first quadratic has
inducing break \(2i-j\) and conjugate height \(2L-j\ge 2i-j\).
A smaller self-twist could not interchange its inducing lines
since its restriction would have smaller break. Its trace
weight is therefore at least \(2i-j>j\) by the trace calculation
in Proposition~\ref{calcs:F2.32}. The displacement
\(r-q=\delta-2j>j\) gives the same strict bound for the second
trace weight. Since \(r=2m-3j>3j\) and \(j<2v_H(2)\), a
geometric self-twist of the second quadratic of least break
\(\le j\) would give equality of that break with the trace
weight after tame splitting, a contradiction.

The least self-twists of \(Y\), with zero adjoined, act by
permutations on its two inequivalent wild summands over \(H\).
In the kernel, a character other than zero and the chosen one
would give a nontrivial self-twist of the second quadratic of
break \(\le j\), since the Herbrand function for restriction
is the identity up to \(j\). The binary space has dimension
at most two. An odd orbit as in \eqref{calc:243a} thus has size
one or three. If instead \(j=i\), \(3i<\delta\), use the
presentation whose inducing character differs from \(\kappa_P\)
at break \(B_0=4i-\delta<i\). In the present lower range this
is case II of Lemma~\ref{calcs:F3.12} or the second field
of Lemma~\ref{calcs:F3.14}. Every Weil conjugate has the same distance to
\(\kappa_P\) on wild inertia, since the positive upper groups
are normal and \(\kappa_P\) is defined over the base. Two
distinct such lines would give a self-twist of break \(<i\).
Thus the line is invariant over the field of the induced mark. The eigenline
argument of \eqref{calc:243a} gives the required induction there.

In the lower range we can therefore finish the descent after
the induction on actual presentations by treating at most one
tame cubic over the field of an induced mark. The marked lift
is the one in Proposition~\ref{calcs:F2.8}. On the minimizing
ball \eqref{eq:calculation-238} gives the cube of each
discrepancy, since the two permutation signs agree. Use the
signed value at the mark and the removal of odd powers in
step~(5) of Lemma~\ref{calcs:F2.24} for the normalized ratios.
For scalars, unequal depths and distinct leading square, the
discrepancy in Proposition~\ref{calc:255wn} is already of
two-power order, since \(E/F\) is totally ramified quadratic.
In the virtual tensor \(WA\) of Lemma~\ref{calcs:F3.3} the
rank and Swan vanish and every term has positive slope. The
two quadratic references restrict with the same correction
on their valuation labels. Thus the unramified permutation
determinant contributes one and the discrepancy upstairs is
its cube. For positive nonminimizing contacts use just the
descent step of Proposition~\ref{calcs:F3.17} after equality
upstairs. These deductions are made after the simultaneous
induction below, so none provides a generic sign for that induction.

For a primitive mark pass to its cubic from Proposition~\ref{calc:255vt}. There the two restrictions give the prescribed comparison on the projective inducing field and its companion (for the nonnormal descent use Proposition~\ref{calc:255wc} and the marked comparison on the cubic to fix the possible unramified sign). Hence use the induced assertion there. The minimizing ratios descend by the odd tame comparison of Lemma~\ref{calc:255wa}, as the permutation correction is identical at the two equal Swans. The marked value is fixed by Proposition~\ref{calcs:F2.17} and the scalar ratios descend by Corollary~\ref{calc:255wf}. Equivalently on passing first to the unramified quadratic use Lemma~\ref{calcs:F2.24} on the entire minimizing ball and the signed marked value over the ground field.

\proofstep{2}{Induction on the ramification gap}\hypertarget{proofstep:6856919}{}
For an induced mark set \(\delta=2m-u>m\ge3i\).
The reduction at the end of Lemma~\ref{calcs:F3.15} leaves
\(j=w\le B_0=u-2L<i\). Write \(g=\delta-3j>0\) and after odd scaling choose odd \(k\) with
\(0<k-j<\min(i-j,g/6).\)
Both endpoints of the interval scale with the odd
ramification index. Once its length exceeds two, it contains an
odd integer. In particular \(k<i\le2e_F\), including at a
maximal inducing break. The recovery of the trace digit in
Lemma~\ref{calcs:F3.15} requires no congruence on \(u\)
modulo four. With \(B_k=u-2(m-2k)=4k-\delta\), one has \(B_k<j\), \(B_k\) odd and
\begin{equation}\label{eq:calculation-281}
\fitmath{.86\linewidth}{\delta-3B_k=4g-12(k-j)>2g.}
\end{equation}
Induct on the least \(n\ge0\) with
\(2^ng/\delta\ge1\), unchanged by scaling. Since \(j>0\),
no input has \(n=0\). The boundary \(B_k=0\) is excluded by
oddness. When \(B_k<0\) we use \eqref{calc:305k} directly. For \(B_k>0\) the field count and second presentation in Lemma~\ref{calcs:F3.14} give \(j_1=k,\ w_1=B_k\), with trace weight at least \(B_k\). By Lemma~\ref{calc:255wz} up to the change to \(H_0\), the generic cases required in Lemma~\ref{calcs:F3.15} have \(j'=w'=B_k<k\), hence strictly smaller \(n\). This step only uses the exhibited presentations. There is no requirement that the new self-twist be the smallest one.

\proofstep{3}{A trace deformation of the mark}\hypertarget{proofstep:6858217}{}  Work at the chosen scale and then over large residue fields. Change the trace coefficient of the ordinary polynomial of \(T\) by a residue variable times a fixed ground element of valuation \((k-m)/2\). Keep the norm fixed and extend the ordinary labels regularly as in Lemma~\ref{calc:255uu}, Lemma~\ref{calcs:F2.24}, retaining the original value at zero. Denote the resulting mark by \(T_s\), and its coefficient by \(\gamma_s\). For \(s\ne0\) its trace weight is \(k\), hence its least inducing break is \(k\) by Proposition~\ref{calc:255wh}, since \(k<m/3,\ k<2e_F\). Take an induced presentation \(P_k,\chi_k\) where needed. No regular choice of \(P_k\) is involved.

Keep \(H,\nu\) fixed. For all the probes \(R_\lambda\) of \eqref{eq:calculation-248} the distance to the mark stays \(p_H=m-w\): the original displacement has weight \(w\) and the perturbation has strictly higher weight. In fact \(U_s=(T_s)_H/\nu\) is irreducible.
The twist by \(\kappa_H\) has positive distance \(w\) by
Mackey, since \(w<k\) and the original inducing break is
also greater than \(w\). The Swan of \(U_s\) is \(r=2m-3w\) by
\eqref{eq:calculation-248} at \(\lambda=1\).
Here \(p_H=m-w>m/2\), so the tame calculation following
that identity fixes the leading norm digit before we choose
\(V_s\). The two recovery calculations of
Lemma~\ref{calcs:F2.24} now give regularity of \(U_s\). We use normalized ordinary polynomials for \(U_s\) and \(V_s\) with the original difference fixed, and normalize the second law against the first above \(t\). For displacement \(r-q\) below the ordinary cutoff this uses \eqref{eq:calculation-196}; in the common group one can simply impose the relative ordinary law of height \(q\) above \(t\) and use the last-column adjustment of Lemma~\ref{calc:255wq}. Equivalently keep the fixed polynomial difference and extend the normalized law by matching the polar above \(t\), since \(r-q+2(t+1)>r\). Choose regular extensions with the given specialization, as in Lemma~\ref{calcs:F2.24}. Thus the distance is exactly \(q=u-w\) everywhere, including when the leading change is a label digit. Set \(Y_s=\Ind_{H/F}(\nu V_s)\).

For any \(Q_s=(T_s)_\eta,\ h(\eta)<R\), the same probes against \(R_\lambda\) still have distance \(p_H\). The corresponding \(U_{Q_s}\) has distance \(<q\) from \(U_s\): the two terms give the bound \(h+\max(h,w)-w\) at positive height \(h\), using the twist of the original mark at distance \(w\). Thus \(V_s,U_{Q_s}\) have constant positive distance \(q\). This proves regularity of the signed ratios on the full compact ball by Lemma~\ref{calcs:F2.24}, including comparison with the marked value at zero. All these distance assertions concern rank two.

\proofstep{4}{Induction on the punctured parameter line}\hypertarget{proofstep:6860754}{} Suppose that the deformation parameter \(s\) is nonzero.  Over \(H\), the presentation of \(U_s\) at \(P_k H\) has break \(2k-w\) and conjugate height \(L_*=2L_k-w\). Here \(L_k=m-2k\). The distance from \(V_s\) is
\(q=u-w=L_*+B_k\). It is greater than \(w\), since
\(u>2L\) and \(w<i\le L\).

\noindent\(\bullet\)\enspace If \(B_k<0\), then \(q<L_*\).
Proposition~\ref{calcs:F3.11} over \(H\) gives a change of
the inducing line on \(P_kH\) of exact height \(q\).
Inducing it first to \(P_k\) gives an irreducible quadratic of odd Swan \(q+w=u\): the break of \(P_kH/P_k\) is \(w\), and a split induction has two characters differing by that quadratic character, necessarily of the same height if the given line has height \(q>w\). Thus \(Y_s\) is exactly \eqref{calc:253b} at \(T_s\). Apply \eqref{eq:calculation-95}, since \(u<2L_k,\ u<m\). Here the tensor at the minimum need not be irreducible.

\noindent\(\bullet\)\enspace If \(B_k>0\), the field count in Lemma~\ref{calcs:F3.14} first gives the induction of \(V_s\) at a field differing from \(P_kH\) by a character of height \(B_k<w\). The two fields are distinct and the tensor is induction of a line of odd total Swan \(r+q\) over \(H\). The last upper
break of the compositum over \(H\) is \(2k-w\). In fact
both fields have this break and the product has break
\(B_k<w\). We have
\[
 r+q-4(2k-w)=2m+u-8k=4(m-3k)+B_k>0 .
\]
The conjugate-line argument of Lemma~\ref{calcs:F3.13}
therefore gives pure slope \((r+q)/4>2k-w>w\).
Induction gives Swan \(2m+u\) over \(F\) and a slope of
exact denominator eight. This verifies membership as in Lemma~\ref{calc:255wr}. We apply the second induction and specialization of Lemma~\ref{calcs:F3.14}, Lemma~\ref{calcs:F3.15} at \(k\). Their required inputs have strictly larger \(g/\delta\) by \eqref{eq:calculation-281}, so their absolute signs are known by the induction hypothesis.

\proofstep{5}{Specializing the signed comparisons}\hypertarget{proofstep:6862503}{}  When \(B_k>0\) first specialize the punctured family
at \(1\), using the comparisons at the smaller induction
index from \eqref{eq:calculation-281}. Together with the
split case \(B_k<0\) this supplies the generic comparisons
for the moving-mark family. Now apply Lemma~\ref{calcs:F3.15}
at \(0\). Its steps~4 and~5 established regularity at every
fixed nonminimizing contact without assuming a signed identity
there. Thus this is one induction on all the comparisons.
\end{proof}

\begin{proposition}[All positive nonminimizing contacts]\label{calcs:F3.17}\label{calc:255xd}
Assume \(m>4e_F\) and \(2L<u<m\), and put \(R=u/2\). The individual signed comparison holds at every quadratic \(Q\) with
\begin{equation}\label{eq:calculation-282}
\fitmath{.86\linewidth}{R<h=S_F(T,Q)-m<m.}
\end{equation}
\end{proposition}
\begin{proof}
\proofstep{1}{Specialization at fixed contact}\hypertarget{proofstep:6869062}{}
In Lemma~\ref{calcs:F3.15}, steps~4 and~5 treat the
same test distance \(h\) on the compact and arithmetic sides,
including \(h=p_H\). Step~6 specializes their equality, and
Proposition~\ref{calcs:F3.16} supplies its generic hypotheses.
This gives the comparison at the scaled inputs.

\proofstep{2}{Descent}
For descent take the normalized comparison by the squared quadratic reference, as above. The ordinary multiplier quotient for a displaced test lifts on its actual intersection by the norm calculation of Lemma~\ref{calcs:F5.3} used in Proposition~\ref{calcs:F1.15} after \eqref{eq:calculation-181}; in the common group this is the usual quadratic norm lift. The compact expression is also the normalized rank-two scalar ratio of \eqref{calc:270b} or \eqref{calc:267a}, so the same power calculation applies to the relative rank-two factor and its two line references. For clarity on the arithmetic side the Swan difference of the rank-zero ratio is zero and all slopes are positive. Indeed an inertia invariant would identify irreducible wild restrictions of the two inputs, impossible by the ranks, or for the reference by positive distance. The tame permutation determinant therefore contributes no correction (use the same odd towers as Proposition~\ref{calcs:F1.15}); in the nonnormal cubic the permutation determinant is unramified. Thus the discrepancy is killed by an odd power. To exclude an odd ambiguity even when all auxiliary degrees have a common factor, apply the descent argument of Proposition~\ref{calc:255vw}. Here its hypotheses hold as follows. Agreement after the odd extension holds for all tame changes of the test. The tame twisting classes of the arithmetic root and of the reference embed by \cite[(4.21.3)]{DeligneHenniart}, by the absence of wild invariants just checked. The extra action beyond the reference is trivial on tame changes by the principal arguments in the displayed formula. Thus the original discrepancy is unchanged by tame twists, and also by unramified twists by equality of conductors. By Proposition~\ref{calc:255vy} move twists to the test and normalize both input determinants to two-power order. Normalize the mark separately by a tame and unramified twist, retaining its inducing fields and using \eqref{calc:258a} for the relative centre. An automorphism fixing the dyadic roots then carries each wild-irreducible input to an unramified twist of two-power order as in Proposition~\ref{calcs:F2.20}. The arithmetic and quadratic reference roots therefore have two-primary conjugation quotients. The remaining compact values have the same property by total ramification and the central restrictions. The odd-order discrepancy is fixed by every such automorphism, hence is one. For a primitive mark use the marked cubic transfer of Proposition~\ref{calc:255vt} and the square already proved in Corollary~\ref{calc:255wf}.

Together with Proposition~\ref{calcs:F3.16}, Proposition~\ref{calc:255wn}, and the marked bijections, this gives the unmarked two-sided signed result for \(2L<u<m,\ m>4e_F\) and its scalar saturations. In fact any other marked choice has the same answer by the uniqueness at its pair of fields, or by the signed local converse on the compact side. Surjectivity and injectivity at the common minimizing locus then follow from the fixed-mark inverse; the locus is intrinsic by the conductor comparison. We apply Proposition~\ref{calcs:F2.22} to move the scalar between inputs. The assertion concerns these supercuspidal classes. The range \(m\le u\) is treated separately.
\end{proof}

\paragraph{Dependence on the absolute ramification index.}
For the later application in Proposition~\ref{calcs:F5.12},
suppose \(2L<u<m<4e_F\). The preceding proofs use the
marked comparison and the split range \eqref{calc:305k} as
inputs. Once these are available at the new scale, the bounds
in this section persist. In fact
\[
 k<i\le m/3<2e_F,\qquad
 R<m/2<2e_F,\qquad R<2L,\qquad w/2<e_F
\]
for the deformation break \(k\) and the block distance \(w\).
The square estimates of Proposition~\ref{calcs:F3.4} use
\(R<\min(2L,L+2e_F)\). In the induced block of
Lemma~\ref{calcs:F3.9} the new label bound \(q-1\) can
exceed \(r/2\). It is the joint quotient
\eqref{eq:calculation-274}, valid for every \(L\le R<m\),
that permits this substitution. The induction on the gap and
the two contact calculations use \(3i\le m<\delta\)
and \(r-q=2(p_H-R)>0\). All these comparisons are homogeneous
under odd tame scaling.

\section{The last scalar and quadratic signs}\label{app:F4}\runningguide{Part \thepart\quad\S\thesection\qquad The last scalar and quadratic signs}

For $m\le u<2m$ the last obstruction occurs at equality in the self-twist estimate. We vary the conductor by two and apply the preceding Fourier calculation to both the quotient and the product of the angular functions.

\subsection{Signed specialization and the exterior discrepancy}

\begin{lemma}[Signed specialization from two quadratic probes]\label{calcs:F4.1}\label{calc:255xe}
Fix \(1<m\le u<2m\) in the upper range and work at a scale with
\(u\equiv1\pmod4\). On a residue line or a punctured residue line
let \(Y_s\) be actual arithmetic inputs, with minimizing marks
\(T_s\) of Swan \(m\). Fix a special parameter \(s_*\). Assume the
same conductor geometry and minimizing-ball description there.
Use the following hypotheses over the residue extensions in question.

\begin{enumerate}
\item The mark, the determinant and the signed values are regular
in the sense of Lemma~\ref{calcs:F2.24}, with fixed residue and
valuation normalizations. This includes the ratio of the marked
value to its value at a fixed parameter, the ratios to the mark
jointly in the free coordinates of the entire minimizing ball,
and the other comparisons to be specialized at fixed depth and
contact. Outside the ball keep the leading displacement fixed.
The mark has fixed leading norm digit. The free tame action at
the mark is given by an invertible regular digit. All other
varying residue factors are trivial or cancel in the comparisons.
\item At fixed test bounds the trace expressions have uniformly
bounded degrees and denominators. Away from a bounded number of
parameters, for each \(s\) there is a compact quartic in the
even row, with centre \(\det Y_s\) and the given minimizing
mark of pair Swan \(2m+u\), realizing the signed table at that
parameter.
In particular the same quartic realizes the marking and all the
free probes. No regular choice of these quartics is assumed.
\end{enumerate}

Then in each sufficiently large such residue extension one compact
quartic at \(s_*\) realizes the entire minimizing ball and all the
specified comparisons through the fixed bounds, with their individual
signs. In the nonsplit fixed-pair application with \(m\ge5\), with the compatible
lifts and degree choices described at the end of the proof, these
comparisons hold for the ground inverse as well.
\end{lemma}
\begin{proof}
Fix the scale and precision first. Write \(k'\) for the working
residue field, \(|k'|=2^N\). Regularity of a phase allows a constant
depending on the field and on fixed test data. The remaining
factor is a polynomial trace phase in the varying coordinates,
allowing inverse Frobenius and, on a punctured line, Laurent
powers. No negative power of a coordinate that can vanish is used.
An invertible regular digit means a unit in this perfected
coordinate ring. Pointwise nonvanishing on a single finite
field would not suffice.

We shall use Lemma~\ref{lem:bounded-diff} for identities of such
phases. Fix the free coordinates in an identity, leaving \(s\)
variable. The bounds on degrees, denominators and the number of
exceptions give a size threshold independent of those fixed
coordinates. Explicitly, remove the constant by dividing by
a good value. After clearing inverse Frobenius powers let \(D\)
bound the number of nonconstant exponents in the difference
of the two trace expressions, \(A\) their absolute values and
\(C\) the number of exceptions. It suffices that
\(2^N-1>\max(A,(C+1)(1+ND))\). Indeed at most \(1+ND\)
frequencies occur, so there are \(C\) consecutive missing
frequencies, and no nonconstant exponent contributes at frequency
zero. This bound applies in the Laurent coordinate on a punctured
line as well. Above it the identity holds at \(s_*\) for every
choice of the coordinates. In particular the number of identities
need not be bounded. The specialization takes place in one field,
with the actual constants in that field.

\emph{Two measurements of the polynomial.}
Write
\[
 u=4a_0+1,\quad R=u/2,\quad \delta=2m-u=2c+1,\quad
 j=(u+1)/2=2a_0+1,\quad d=\lceil j/2\rceil=a_0+1 .
\]
Here \(j,c,d\) refer to the compact calculation.
Use \eqref{calc:254a} with the mark polynomial \(f\) and root \(z\).
At a generic parameter present the realizing quartic at this mark
with its specified recursive label, by the normalization in the
proof of Proposition~\ref{calcs:F5.1}. For an affine \(h\) with
\(v_E h(z)\ge c+1\), put \(f_h=f-\varpi h\) with root \(z_h\)
and field \(E_h\). Transport the label by \eqref{eq:calculation-313}
and extend it regularly as in Lemma~\ref{calcs:F2.24}, taking
the marked label at \(h=0\). All these tests minimize.
Multiplication of the transported label by any character trivial
on \(U_{E_h}^d\) preserves the recursion. By \eqref{calc:262a},
the ratio of the two signed values evaluates that character on
\begin{equation}\label{eq:calculation-283}
 -\varpi^{-2m}\big({\sf A}+{\sf B}h-h^2\big)(z_h)
 \pmod{U_{E_h}^d}.
\end{equation}
Indeed \(f(z_h)=\varpi h(z_h)\) in \eqref{calc:254a}. The
quartic field action has cancelled. We use \(h=0\) and one
monomial of order \(c+1\). Both arguments have the same leading
digit in the affine bases, since \(v_E{\sf A}(z)=\delta\) and
\(v_E{\sf B}(z)\ge c+1\). To see exactly what the tame probes determine,
write \(M=2m+u\), \(R_h\) for the argument in
\eqref{eq:calculation-283}, and \(n_0=\overline{N_{E_h/F}z_h/\varpi}\).
This last digit is independent of \(h\) since \(v_E h\ge1\).
We have \(v_{E_h}R_h=-M\). The digit
\(\rho_s=\overline{z_h^M R_h}\) is also independent of \(h\).
Indeed the linear monomial of \({\sf A}\) leads,
\(\overline{z_h^2/\varpi}=-n_0\), and the two terms containing
\(h\) have order at least \(\delta+1\) inside the parentheses.
Consequently
\[
 \overline{\varpi^M N_{E_h/F}R_h}=n_0^{-M}\rho_s^2 .
\]
Let \(\tau_s\) be the prescribed invertible digit for the
arithmetic action at the mark, so twisting the mark by any
residue character \(\eta\) trivial on \(\varpi\) multiplies
its signed value by \(\eta(\tau_s)\). Generically the compact
action at \(h=0\) is \(\eta(n_0^{-M}\rho_s^2)\).
Character separation gives \(\rho_s=(n_0^M\tau_s)^{1/2}\).
Use this inverse Frobenius formula on the entire parameter
space, including the omitted point. It gives a regular digit
and its inverse without specializing a varying multiplicative
character. Norm pullback from \(F\) acts by squaring on residue
characters of this ramified quadratic, so these variations
exhaust the residue actions. Uniformizer values may be adjusted
separately by unramified twisting.

Here is the extraction of each subsequent digit, including at an
omitted parameter. At grade \(i\), \(1\le i<d\), vary the label
by an extension of the character
\[
  1+z_h^i x\longmapsto
  (-1)^{\operatorname{Tr}_{k'/\mathbb F_2}(t\bar x)},
  \qquad t\in k',
\]
trivial above that grade, with trivial residue and uniformizer
values. Take the regular extensions of Lemma~\ref{calcs:F2.24}.
Divide the measured character evaluation by its value on the
already reconstructed approximation. At every generic \(s\) the
result for all \(t\) is
\((-1)^{\operatorname{Tr}_{k'/\mathbb F_2}(t b_i(s))}\),
where \(b_i(s)\) is the relative digit. To remove any normalization
depending on \(t\), divide by the same expression at one fixed
generic \(s_1\). We know \(b_i(s_1)\) by finite-field duality.

Use the Teichm\"uller expansion in step~(1) of the proof of
Lemma~\ref{calcs:F1.21} at a common denominator \(2^b\), \(b\ge1\).
In the exponent modulo \(2^b\) take the Fourier coefficient of
\([t]\) on \(k'^\times\). On the measured side only terms in the
doubling orbit of the linear monomial contribute. For large \(N\)
these are precisely bounded Frobenius shifts of that monomial,
so the coefficient is a regular truncated Witt vector in \(s\).
For clarity, a frequency \(a\) in the bounded list can
contribute only if \(2^r a\equiv1\bmod(2^N-1)\).
After clearing inverse Frobenius powers, compare the two
directions of this congruence, using the shift of size at most
\(N/2\). For large \(N\) it is then an equality of integers.
Thus only powers of two in the fixed list contribute, each
by the corresponding inverse Frobenius applied to its
coefficient. On the generic set the result is
\[
 2^{b-1}[b_i(s)-b_i(s_1)]\pmod {2^b}.
\]
Indeed the trace expands into the \(N\) distinct frequencies
\(2^r\), \(0\le r<N\), and Fourier inversion divides only by
\(2^N-1\). Take the top Teichm\"uller digit of the computed
coefficient, using inverse Frobenius for the corresponding Witt
coordinate, and add \(b_i(s_1)\). This is a regular prescription
on the whole line agreeing with every generic digit. We have
not assumed character orthogonality for an unknown realization
at \(s_*\).

The first probe determines \({\sf A}\) through order
\(\delta+a_0\). Transfer this affine approximation to \(z_h\),
subtract it from the second measurement after removing the known
prefactor, add \(h^2\), and divide by \(h\). This determines
\({\sf B}\) through order \(\delta+a_0-c-1=c+a_0\). The affine
identifications preserve valuation. Set the later digits to zero.
The valuation bounds of \eqref{calc:254a} still hold, giving an
actual quartic field \(D\) at every parameter. In the common basis
\(1,b,y,by\), where \(y=f(b)/\varpi\), the omitted terms change
the last column of \(\beta\) in grades at least
\[
 -u+2d=2-j,\qquad -u+2d-1=1-j .
\]
Both grades pair trivially with the grade-\(j\) lattice in
the matrix trace. The recursive matrix character on \(H\) is
therefore unchanged, as in steps~(2)--(4) of the proof of
Proposition~\ref{calcs:F5.1}. Every generic
realization admits a presentation at this very coefficient.
This is where the oddness of \(j\) matters.

\proofstep{1}{Recover the full signed law}\hypertarget{proofstep:6879633}{}
Write \(Q_h\) for the transported test, \(J_s(Q)\) for its signed
arithmetic comparison value, and \(\gamma_h,\chi_h\) for its
coefficient and label. For each \(h\) as above define
\[
 L_s(h)=
 \frac{J_s(T_s)}{J_s(Q_h)}
 \frac{\psi_F(4\Tr\gamma-4\Tr\gamma_h)
             \chi_h(f_\beta(\gamma_h))}
      {\chi_E(f_\beta(\gamma))}.
\]
In \eqref{eq:calculation-210} the quotient of test polynomials
at \(\beta\) is \(1-h(b)/y\). Hence, at a generic parameter,
\(L_s(h)=\lambda_D(1-h(b)/y)\) for all \(h\) simultaneously.
The displayed formula is regular jointly in \(s,h\), since
the field arguments have the same leading digits as at the mark
and the residue factors cancel. It involves no unknown field
character.

Work modulo \(U_D^{2m+1}\), on which \eqref{calc:255a} is trivial
by the ordinary law. Use the generation argument of
Proposition~\ref{calc:255l}, also valid for \(u=m\) as in
Proposition~\ref{calcs:F5.1}. For odd grade \(n\) prescribe
the digit of \(x=-h(b)/y\) by a multiple of \(1\) or \(b\)
times a power of \(\varpi\), since \(\delta+n\) is even.
At an even grade choose a fixed nonzero grade-one digit of \(x\)
and vary the grade-\((n-1)\) digit of \(x'\). Use
\[
 \frac{(1+x)(1+x')}{1+x+x'}=1+\frac{xx'}{1+x+x'}.
\]
The three units are tested because the space of allowed \(h\)
is additive. This prescription includes the zero target digit.
Divide out the chosen product and proceed to the next grade.
All divisions of digits use prescribed invertible leading terms.
Using the same products of the \(L_s\) defines a regular function
on the whole principal quotient, before asserting multiplicativity.

On residue lifts take the prescribed centre \(\omega_s=\det Y_s\).
Set \(d_0=g_\gamma(\beta)=\varpi^{-m}y\) and prescribe its value by
\[
 C_s=J_s(T_s)^{-1}\chi_E(f_\beta(\gamma))
                        \psi_F(2\varpi^{1-a}B_1),
 \qquad a=(m+1)/2 ,
\]
using \eqref{calc:262a}. Since \(v_D(d_0)=-(2m+u)\) is odd,
choose \(p,q_0\in\mathbb Z\) with \(-(2m+u)p+4q_0=1\).
Use the uniformizer \(d_0^p\varpi^{q_0}\) and assign it
\(C_s^p\omega_s(\varpi)^{q_0}\). Together with the unit
prescription this defines a function \(\lambda_s\) on \(D^\times\)
without extracting a root. In fact the only relation between
the valuations of \(d_0\) and \(\varpi\) is generated by
\((4,2m+u)\). It suffices to check the single unit identity
\[
 \lambda_s(d_0^4\varpi^{2m+u})=C_s^4\omega_s(\varpi)^{2m+u}
\]
once the unit law holds. Indeed any two presentations of the
same element as a unit times powers of \(d_0,\varpi\) differ
by a power of this relation.

\emph{Simultaneous verification.}
Test the principal product law on two arbitrary unit arguments,
the recursive restriction \eqref{calc:255a}, the centre on units
and the displayed valuation relation.
For generic \(s\) the constructed function agrees on the generators
with the field character of a single realizing type. Thus all
these identities hold there, including the valuation relations.
For a valuation relation, first take its prime-to-two part.
After division by its value at a generic parameter this part
can only come from a fixed residue character on an invertible
regular leading digit. A unit in the perfected polynomial ring
of the line is constant, and on the punctured line is a constant
times a power of the parameter with dyadic denominator. In the
latter case the varying factor is a multiplicative character
of \(k'^\times\). Constancy off a bounded set forces it to be
trivial for large \(k'\), since a proper coset has at most half
the elements. In the normalized applications both residue
actions are already trivial.

The remaining identities are regular trace phases up to fixed
constants. Multiplication in the valuation basis uses the
two affine polynomials, and the normalized trace
in \eqref{calc:254b} reads an affine coefficient without dividing
by a varying different. After the fixed number of grade operations
the degree and denominator bounds are still uniform. The
specialization argument at the start of the proof gives every
identity at \(s_*\). In particular \(\lambda_{s_*}\) is an actual
character extending the recursive law. By the extension argument
of \eqref{calc:255a} and \eqref{calc:257a} it gives an extended
type and hence a compact quartic with the required centre.

Now test the signed formula at each minimizing test against that
same prescription. Normalize by \eqref{eq:calculation-196} as in
Proposition~\ref{calcs:F1.26}. Here \(c+1\le a\),
\(2d\ge a\) and \(2d+c+1>m\), so the polynomial still has
displacement at least \(c+1\) and the remaining label change is
trivial on \(U_{E_h}^d\). This covers the full ball. At the
other tested depths use \eqref{eq:calculation-211} for one
quadratic test and \eqref{calc:257b} for a scalar.

At equal depth outside the ball, multiply the ratio
\eqref{eq:calculation-125} by the squared quadratic factor
\eqref{calc:270d}, also for distinct leading digits.
In the notation of Lemma~\ref{calc:255aw} we have
\(0\le v\le c\), since \(2v<\delta=2c+1\).
For \(v>0\) the ordinary adjustment at fixed contact is regular
by the trace pairing of \eqref{eq:calculation-196}.
For \(v=0\) the intersection starts at grade \(a\), where
both labels are already ordinary. The quadratic reference
is regular by Lemma~\ref{calcs:F2.24}.

At the first distance outside the minimum, \(v=c\).
Keep \(X,M,Q,\theta,\kappa\) as in Lemma~\ref{calc:255aw}.
Since \(m-v=j\) is odd and \(a-v\le d=(j+1)/2\),
the integral \(I\) there is over \(U_E^d\).
For \(e=1+x\) in this group the ordinary law gives
\[
 \theta(e)\kappa(QM_e)=\kappa(-QM_x)\kappa(QM_e)=\kappa(Q).
\]
Thus \(\overline I/I=\kappa(-2Q)=\psi_a(-2\varpi Q_1)\).
The full quartic factor at this boundary is
\[
 \lambda_D(\varpi^{-m}X)^{-1}\Lambda'(-\varpi^{-2m}M)
       \,\psi_a\big(2\varpi(B_1-2Q_1)\big).
\]
This includes \(c=0\), when the leading digits are distinct.

At unequal depths the dominant term
fixes the leading resultant arguments. For a scalar shift use
Proposition~\ref{calc:255bc}. Thus after the stipulated residue
cancellations these too are regular phase identities, including
their fixed induction constants. They specialize simultaneously
by the same bound. No intersection of the exceptional sets of
all the test identities is required.

\emph{Identification and descent in the nonsplit application.}
Use a working scale large enough for
Propositions~\ref{calc:255vb} and~\ref{calc:255bm}. Include both
inducing tables at the special pair and the scalar heights through
\(\lfloor3m/4\rfloor+1\). The inducing tests used for
identification may all be taken irreducible of depth \(m/2\)
by Lemma~\ref{calc:255xq}.
Step~(3) of Lemma~\ref{calc:255xq} identifies the specialized
class with the fixed-pair inverse in that field, by
Propositions~\ref{calc:255vb}, \ref{calc:255bm}
and~\ref{calc:255vd}. This uses the two fields at the special
point only. In particular enlarging the finite test bound does
not change the identified inverse.

Apply Lemma~\ref{calcs:F2.1} over the field of the induced
presentation. Fix the tame scale and the precision first. A further
unramified extension of sufficiently large odd prime degree meets
the residue bound without changing the scale. Repeating the
construction away from the primes of the first tower gives two
coprime total degrees.

The lifted marked class is the actual inverse by
Lemma~\ref{calcs:F1.30}. The signed power identities of
Proposition~\ref{calc:255tb} and Lemma~\ref{calcs:F5.3}
therefore give two relatively prime powers of the same ground
discrepancy equal to one. This proves equality over the field of
the induced presentation. If an auxiliary cubic is needed, make
these scale choices \emph{after} passing to it, using its own
ramification index and residue degree. A ramified cubic reverses
the congruence and an unramified cubic preserves it. The two
coprime degrees are relative to the auxiliary field. They leave the cubic step
itself to be checked separately. In step~(4) of the proof of
Proposition~\ref{calcs:F4.2} below, the marked comparison and
sign argument for this step, including the nonnormal case, are
applied only after the present specialization.
\end{proof}

\begin{proposition}[Signed comparison from the strict self-twist bound]\label{calcs:F4.2}\label{calc:255xf}
Let \(m>4e_F,\ m\le u<2m,\ 2L<u\), with \(i\) the least inducing break of the minimizing \(T\) after splitting a primitive mark, \(L=m-2i,\ \delta=2m-u\). Write \(j_{\min}\) for the least break of a quadratic self-twist of \(Y\) on wild inertia in ground upper numbering, as in \eqref{calc:243a}. There is full individual signed agreement with the fixed-mark inverse whenever
\begin{equation}\label{eq:calculation-284}
\fitmath{.86\linewidth}{3j_{\min}<\delta .}
\end{equation}
This includes equality of the answers across markings there. The argument also proves that any input still to be treated has
\begin{equation}\label{eq:calculation-285}
\fitmath{.86\linewidth}{{\ \delta=3\min(i,j_{\min})\ } .}
\end{equation}
The equality is one of rational breaks before tame scaling. In particular the projective degree of the auxiliary field cannot be ignored.
\end{proposition}
\begin{proof}
\proofstep{1}{Reduction to an actual quadratic induction}\hypertarget{proofstep:6886484}{}  We use \(H,\nu,U,V,r,w,q,p_H\) of Lemmas~\ref{calc:255wa} and~\ref{calc:255wk} with \(j\) the break of \(H/F\). Work first with \(w=j<i,\ 3j<\delta\). The self-twist need not be minimal. As in Lemma~\ref{calc:255wq} one has
\begin{equation*}
\fitmath{.987\linewidth}{r=2m-3j,\quad p_H=m-j>R,\quad q=u-j,\quad
       r-q=\delta-2j>j .}
\end{equation*}
Indeed the restriction of the self-pair of \(T\) gives \(r\) using the twist distance \(j\), and the other identities follow by induction. For this application \(T\) is induced. We use Lemmas~\ref{calc:255xe} and~\ref{calc:255ve} at each step.

We record how a field is chosen in these deformations.
For a representation irreducible on wild inertia, a geometric
self-twist determines a line of intertwiners. Over its stabilizer
the action by conjugation on this line gives the unique
self-twist extending the given one. Indeed the square of an
intertwiner for a quadratic character is scalar, and two
extensions fixing the representation would have a quotient
intertwiner commuting with wild inertia. The eigenspaces of
the first intertwiner give the two conjugate inducing spaces.
Restriction to a tame extension keeps these spaces and their
actions whenever the character is already defined.

In particular a quadratic of odd Swan \(s\) with least
geometric break \(l<s/3\) has its least inducing field over
the working base. Otherwise realize two distinct least
characters after a common tame extension, using scaled letters.
On the kernel of the first the second is nontrivial of break
at most \(l\), by Herbrand restriction. It would have to
interchange two lines whose quotient has break \(s-2l>l\).
Thus the least character is unique and the preceding argument
applies. We use this also when a trace digit detects \(l\)
by the rank-two calculation in Proposition~\ref{calcs:F2.32}.

Here are the two deformations and the reason the process terminates. Put \(g=\delta-3j>0\). After a sufficiently large allowed scaling with \(u\equiv1\bmod4\), take an odd \(k\) with
\(j<k<i,\qquad 0<k-j<g/6.\)
Change the trace of \(T\) at weight \(k\) exactly as in Proposition~\ref{calc:255xc}. Since \(k<\min(m/3,2e_F)\), all nonzero parameters have least break \(k\). Keep \(H,\nu\) fixed. As \(k>j\), all the probes \(R_\lambda\) of Lemma~\ref{calcs:F2.24} retain distance \(p_H\) from the moving mark. We first recover \(U_s=(T_s)_H/\nu\) without using \(V_s\).
The restriction is irreducible, since twisting by \(\kappa_H\)
has positive distance \(j\) by Mackey at the least inducing
field of break \(>j\). Formula~\eqref{eq:calculation-248} at
\(\lambda=1\) gives Swan \(r\). Here \(p_H=m-j>m/2\) and the displacement has
weight \(j<k\). The tame calculation following
\eqref{eq:calculation-248} therefore fixes the leading norm
digit of \(U_s\).

For all principal probes of height \(<r/2\) use the two
rank-two calculations of step~(1) of the proof of
Lemma~\ref{calcs:F2.24} at the same fixed contact \(p_H\).
The determinant \((\det T_s)_H\nu^{-2}\) supplies the central
action. Thus the ordinary monic, the principal label and the
relative value at the coefficient of \(U_s\) are regular.
Now \(q=u-j>r/2\), so \(0<r-q<(r+1)/2\).
Keep the normalized monic difference of \(V_s\) from \(U_s\)
fixed. For \(d'=\lfloor q/2\rfloor+1\) we have
\(2d'\ge(r+1)/2\) and \(2d'+r-q>r\). Hence
\eqref{eq:calculation-196} prescribes the matching law from
grade \(d'\), and the character extension in
Lemma~\ref{calcs:F2.24} retains the given label at zero.
Put \(Y_s=\Ind_{H/F}(\nu V_s)\).

At a nonzero parameter \(L_k=m-2k,\ L_*=2L_k-j,\ q=L_*+B_k\), where
\begin{equation}\label{eq:calculation-286}
\fitmath{.86\linewidth}{B_k=4k-\delta<j,\qquad
                   \delta-3B_k=4g-12(k-j)>2g.}
\end{equation}
Here \(L_*\) is the conjugate height for \(U_s\) on \(P_kH/H\) with \(P_k\) a least inducing field of the new mark. The integer \(B_k\) is odd. Apply Proposition~\ref{calcs:F3.11} over \(H\) with
conjugate height \(L_*\) and inducing break \(2k-j\le L_*\).
Indeed \(L_*-(2k-j)=2(m-3k)>0\) and
\(r-(2k-j)-q=g-2(k-j)>0\).
Write \(T_s=\Ind_{P_k/F}\chi_s\) and use subscripts on
characters for norm pullback. If \(B_k<0\), take \(M=HP_k\).
The change \(\beta\) of the inducing line on \(M\) has height
\(q<L_*\). Transitivity gives
\[
 V_s=\Ind_{M/H}(\chi_{s,M}\nu_M^{-1}\beta),\qquad
 Y_s=\Ind_{P_k/F}\bigl(\chi_s\Ind_{M/P_k}\beta\bigr).
\]
Here \(M/P_k\) has break \(j\), so the inner quadratic has
odd Swan \(q+j=u\). A reducible induction
would split into two lines differing by a character of height
\(j\), and their heights would coincide since \(q>j\).
Now \(u<2L_k\), so \eqref{calc:253b} and
Proposition~\ref{calc:255bf} apply. In this branch only the
rank-two calculations of Lemma~\ref{calcs:F2.24} are used,
without its wild irreducibility hypothesis for the whole tensor.

Suppose \(B_k>0\). We have \(0<B_k<j<2k-j\), and \(B_k\)
is odd. Thus \(V_s\) is induced from a field differing from \(P_kH/H\) by a character of height \(B_k\), descending since \(B_k<j\). Equivalently the line is on \(H H_1\), with \(H_1/F\) of break \(k\) differing from \(P_k\) at break \(B_k\). By Mackey the tensor \(V_s U_s^\vee\)
is induced from a line over the compositum of the two
inducing fields over \(H\). Its total Swan is \(r+q\).
The last upper break of that compositum is \(2k-j\), and
\[
 r+q-4(2k-j)=2m+u-8k=4(m-3k)+B_k>0 .
\]
Thus the tensor is pure of slope \((r+q)/4>2k-j>j\)
by the conjugate-line argument of Lemma~\ref{calcs:F3.13},
and irreducible by the odd Swan. Induction to \(F\) gives
Swan \(2m+u\) and slope of exact denominator eight. This
verifies the nonsplit input as in Lemma~\ref{calc:255wr}.

More precisely, let \(\xi\) be the changing character on
\(H\). By the norm bijection below \(j\) in the proof of
Lemma~\ref{calcs:F3.13} there is a unique character \(\xi_0\)
through height \(B_k\) with \((\xi_0)_H=\xi\). The bijection
includes valuation values, so \(\xi_0^2=1\) and
\(\kappa_{H_1}=\kappa_{P_k}\xi_0\) specifies the actual field.
Put \(M=HH_1\), write \(V_s=\Ind_{M/H}\theta\), and choose the
minimizing scalar \(\nu_1\) over \(H_1\) by step~(2) of
Lemma~\ref{calcs:F3.13}, with \(a=i=k,\ b=B_k\).
That norm calculation needs only \(b<k\le L_k\) and
odd pair Swan.
Then
\[
 Y_s=\Ind_{H_1/F}(\nu_1 V_1),\qquad
 V_1=\Ind_{M/H_1}\bigl(\theta\,\nu_M/(\nu_1)_M\bigr).
\]
Thus all values of the inducing character, including the
uniformizer value, are retained. Conjugating the initial line
gives an equivalent ground induction. The same formula applies
in the reverse change of field below.

Rename \(k\) as \(i_1\) and \(B_k\) as \(b\). At this presentation the twist distance is \(b<i_1\), the residual Swan is \(r_1=2L_k+b=u\), and \(q_1=2L_k\) by the self-pair and induction. The first residual quadratic has trace weight exactly \(b\), since its field has break \(b<r_1/3\) and \(b<2v_{H_1}2\). The second trace weight is at least \(b\) by the displacement. If the latter is exactly \(b\), the least break is \(b\)
since \(b<\min(r_1/3,2v_{H_1}(2))\). This gives an actual
inducing character over \(H_1\) by the uniqueness just proved.
Descending its quadratic character below \(i_1\) and changing
the order of induction gives \(j'=w'=b<i_1\). At larger weight, multiply the leading trace difference by a nonzero residue variable \(z'\) with special parameter 1, as in Lemma~\ref{calcs:F3.13}. Fix the other coefficients and extend regularly with the normalized agreement above \(L_k\). For \(z'\ne1\) the second trace weight is exactly \(b\). The fields over \(H_1\) are different by the Mackey argument of Lemma~\ref{calcs:F3.13} since the distance is \(2L_k>2L_k-b\) and the pair Swan is odd. The tensor has slope \((4L_k+b)/4>i_1\), hence these also are actual nonsplit inputs. Induce the same line in the opposite order and use \eqref{calc:242a} and the self-pair as in Lemma~\ref{calcs:F3.13}. We obtain \(j'=w'=b\) with the same \(m,u\). This argument for the second deformation only requires \(b=4i_1-\delta<i_1\) and the stated actual presentation with \(w=b\).

Prove the theorem for \(j=w<i,\ 3j<\delta\) by induction on the least integer \(n\ge0\) with \(2^n g/\delta\ge1\). The initial assertion is empty. The measure is unchanged by scaling. By \eqref{eq:calculation-286} all generic inputs needed in the second deformation have strictly smaller \(n\). At each working scale include all scalar and quadratic
tests through a common depth bound at least
\(\lfloor3m/4\rfloor+1\) in the current indices, large enough
also for the embedded tests under consideration. This includes
the entire minimizing ball and the two local inducing tables
required at the special parameter in Lemma~\ref{calcs:F4.12}.

For \(B_k<0\), Proposition~\ref{calc:255bf} gives one compact
class realizing the whole table at each nonzero parameter.
For \(B_k>0\) the induction hypothesis gives all the individual
values, including the scalars, on one fixed-mark inverse,
either directly or at each generic parameter of the second
deformation. In the latter case apply Lemma~\ref{calcs:F4.1}
at \(z'=1\) and identify the resulting class there by
step~(3) of Lemma~\ref{calcs:F4.12}. Thus at every nonzero
parameter of the first deformation a single compact class
realizes all the required comparisons. The regularity
bounds in step~(2) are uniform in the first parameter.
Indeed fix the scaled field and the test bound before residue
enlargement. For each nonzero first parameter take its actual
\(H_1\) and inducing lines as fixed data in the second family.
At each prescribed precision multiplication in a ramified
quadratic uses two affine coordinates and its two monic
coefficients. Inversion of a unit uses its leading digit and
a finite geometric series. The number of digit operations is
bounded in terms of the precision, independently of the
coefficients. The same is true of extension one grade at
a time in Lemma~\ref{calcs:F1.21}, since each binary reduction
uses just the degrees present and the order of the cocycle.
In the punctured variable the only varying leading factors
inverted are constants times bounded dyadic powers of \(z'\).
Thus a single size bound works for all the inner families,
each with just \(z'=1\) omitted. No regular dependence of
\(H_1\) on the first parameter is required. The outer family
uses the original \(H\) throughout, with only zero omitted.
Apply the two lemmas again at zero in the trace of the mark. Enlarging the original bound gives the
remaining tests since the identified inverse is independent
of the bound.

\proofstep{2}{Signed minimizing comparisons in both deformations}\hypertarget{proofstep:6891368}{}
Write \(w\) for the twist distance, so \(w=j\) in the first
family and \(w<j\) in the second. In both families
\[
 r=2m-4j+w,\qquad p_H=m-2j+w>R,\qquad
 q=u-w,\qquad 0<w<R .
\]
Let \(Q\) vary over the entire minimizing ball in the coordinates
of Lemma~\ref{calcs:F2.24}, and put \(h=S_F(T,Q)-m<R\).
For every \(\lambda\) of height \(<r/2\) the distance from
\(T\) to \(R_\lambda\) is \(p_H\), by induction applied to
\(U\lambda\). As \(h<p_H\), the distance from \(Q\) to
\(R_\lambda\) is also \(p_H\). Hence
\(\Sw_H U_Q=r\) for \(U_Q=Q_H/\nu\).
If \(Q_H\) were reducible, the two inducing lines would have
quotient of height \(m-2j<r/2\). After division by \(\nu\)
their heights would either both be at most \(m-2j\) or be
equal, contradicting the size or the parity of \(r\).
Thus \eqref{eq:calculation-248} recovers the ordinary monic
and label of \(U_Q\) regularly.

In particular, no division by the displacement of \(Q\)
from \(T\) is necessary. Mackey's formula gives
\[
\begin{aligned}
 S_H(U,U_Q)-r
   &=S_F(T,Q)+S_F(T\kappa_H,Q)-2m-w\\
   &\le h+\max(h,w)-w\le q-1 .
\end{aligned}
\]
The last bound follows from \(h,w\le(u-1)/2\).
Put \(a_H=(r+1)/2\). Since \(2q-r=2(u-m)+4j-3w>0\),
the monics of \(U_Q\) and \(U\) agree through relative
weight \(r-q\). Indeed their displacement has weight at
least \(\min(a_H,r-q+1)=r-q+1\), also in the common
ordinary group. Thus the leading difference against \(V\)
is unchanged, even at \(Q=T\). This proves regularity of
the signed ratios by step~(1) of Lemma~\ref{calcs:F2.24}
at the single distance \(q\), also in the split case.
The determinant follows by induction.

For the absolute marked value the leading difference is
fixed in the first family and multiplied by \(z'\) in
the second. First make the tame central action of \(Y\) trivial by a common
ground twist, then that of \(T\) by a further tame twist of the
mark alone. Fourth and second powers are bijective on residue
characters. The second operation keeps both inducing fields and
permutes the test labels within the minimum. Make \(\nu\) trivial
on residue units by changing the decomposition by a tame line on
\(H\). This makes both residual quadratic labels trivial on residue units by their determinants. This normalization suffices by Proposition~\ref{calc:255vy}, with the corresponding test twists. In the second family the polar in
\eqref{eq:calculation-90} is multiplied by \(z'\).
Replace the residue variable \(x\) by \((z')^{-1/2}x\).
The new summand and the summand \(P\) at \(z'=1\) now
have the same nondegenerate polar \(B\) and value one at
zero. Their quotient is therefore \(B(v,x)\) for a unique
\(v\). Its coordinates are regular by additive coefficient
extraction and the fixed inverse pairing. Since
\(P(x)B(v,x)=P(x+v)/P(v)\), the ratio of the normalized
sums is \(P(v)^{-1}\). This calculation uses only units
on the punctured line and applies at \(z'=1\) itself. 

For the free tame action use the digit \(\tau_s\) of
Lemma~\ref{calcs:F4.1}. A residue twist \(\eta\) acts on
the label of \(U_Q\) through the norm from its ordinary field
to \(H\), followed by \(N_{H/F}\). The second-label argument
in \eqref{eq:calculation-89} has the same leading displacement
for all \(Q\) in the ball, since their residual distance from
\(U\) is strictly below \(q\). The ordinary uniformizers also
have the same leading norm. Thus the tame variation equals
that at the mark. In the first family the leading digit is
fixed. In the punctured family the trace term leads since
\(r-q=b\) is odd. Multiplying that term by \(z'\) multiplies
the leading argument by \(z'\). Both quadratic norms are
totally ramified and the additive rescaling is fixed, giving
\[
  \tau(z')=\tau(1)(z')^4 .
\]
The leading Tate argument in \eqref{calc:268b} gives the
same residue rule when using the common ordinary group.
On the compact side the digit \(n_0^{-M}\rho_s^2\) of
Lemma~\ref{calcs:F4.1} equals this arithmetic digit also at
the special parameter, by its construction. Thus the signed
identities with normalized labels restore every residue twist
there. Equality of conductors restores the unramified part.

Keep each nonminimizing test fixed except at positive contact
\(R<h<p_H\) in the family with moving mark. There use the
normalized polynomial difference of order \(m-h\) and transport
the law above \(h/2\) by \eqref{eq:calculation-196}, retaining
the given specialization. This is possible since
\(h>R\ge m/2\), and the change does not affect the leading
displacement against any \(R_\lambda\). At \(h\ge p_H\) the
mark changes by strictly less than \(p_H\).
For the arithmetic calculation use step~(5) in the proof of
Lemma~\ref{calcs:F3.15}, as in Proposition~\ref{calc:255xd}.
Indeed
\[
 S_H(V,U_Q)=2m+2h-4j=2r+2(h-p_H).
\]
In the moving range \(R<h<p_H\), the same probes
\(R_\lambda\) as above give \(\Sw_H U_Q=r\) and recover its
data at fixed contact \(p_H\). Its distance from \(V\) is
\(S=2h-w>q\), odd in both families. Thus
\(r-S=2(p_H-h)>0\) and there is no middle sum in
\eqref{eq:calculation-89}.

We verify the leading digits of both field arguments in that
formula. Write \(K_1,K_2\) for the ordinary fields of \(V,U_Q\),
with coefficients \(\gamma_1,\gamma_2\) and monics \(g_1,g_2\).
The columns have a common norm
\[
 N_{K_1/H}(g_2(\gamma_1))=\Res(g_1,g_2)
                       =N_{K_2/H}(g_1(\gamma_2)).
\]
Write \(\psi_F\circ\Tr_{H/F}=\psi_H^\circ(c\,\cdot)\),
so \(v_H c=j\). Twisting \(Q\) by a residue character \(\eta\)
of \(F^\times\) multiplies the root by
\[
 \eta\big(N_{H/F}(c^{-4}\Res(g_1,g_2))\big).
\]
Indeed the second label occurs with positive exponent in
\eqref{eq:calculation-89}, and the determinant in the additive
change uses the dual twist in dimension four. The argument of
\(\eta\) has order \(-r-S-4j=-2(m+h)\).
In reading its leading digit one may replace \(V\) by \(U\),
since the displacement \(r-q\) is strictly greater
than \(r-S\). Now \(\Ind_{H/F}(\nu U)=T\oplus T\kappa_H\).
The two references have mutual distance \(w<h\), so their
leading displacements at \(Q\) agree and are fixed. This gives
the tame variation of the squared reference in
\eqref{eq:calculation-211}, whose additional testing argument
is principal. Residue characters separate the resulting norm
digit. Both norm steps square residue units, and the uniformizer
norm digits are fixed by the recovery at \(p_H\). Since fourth
powers are bijective on the residue field, each column has fixed
leading digit. Thus their unit evaluations use only principal
characters after the fixed factors are removed.

For \(h\ge p_H\) the input \(U_Q\) is fixed. Its Swan is
\(r+h-p_H>r\) for \(h>p_H\), and is at most \(r\) at equality.
In the split case unequal line heights are both at most
\(m-2j<r/2\), by the conjugate quotient calculation in
step~(5) of the proof of Lemma~\ref{calcs:F3.15}.
Equal line heights give even Swan. Thus at \(h=p_H\)
equality of Swans forces an irreducible quadratic, and the
pair Swan \(2r\) forces distinct leading squares.
This leaves the single cell at equal depth and the unequal-depth
formulas otherwise. For scalar or unequal-depth tests the
restricted input after division by \(\nu\) has depth at least
\(m-j>r/2\) on each constituent. For a distinct leading
quadratic at depth \(m/2\), use \(S_F(Q,R_1)=2m\) and the
upper bound \(m-j\) on both slopes. Thus steps~(5) and~(6)
of the same proof apply with the dominating argument fixed.

Finally, at bounded depth an arbitrary principal label costs
one residue coefficient per grade. After extending the character
already prescribed on deeper units, the remaining choice on
the next quotient is \(x\mapsto(-1)^{\Tr_{k'/\mathbb F_2}(c x)}\).
Here \(k'\) is the residue field of the label. For an unramified
quadratic test, trace transitivity expresses the pairing in two
ground coordinates. The extension in Lemma~\ref{calcs:F1.21}
has bounds independent of \(c\).
The same holds for the preceding angular translation, which
uses a fixed inverse pairing after rescaling. Hence the bound
in Lemma~\ref{calcs:F4.1} applies to every choice of labels in
both deformations, even when the choices vary with \(k'\).

\proofstep{3}{Remaining cases by the least self-twist}\hypertarget{proofstep:6895276}{}  Take the least geometric self-twist as in \eqref{calc:243a}, working in scaled letters. It satisfies \(3j\le r\), and the second residual trace weight is at least \(j\). Put \(j_*,i_*\) as in Lemma~\ref{calcs:F3.9}. The Mackey calculation there uses just \(L\ge i\), the self-pair and \(w<R\). The latter follows from the twist preserving the minimum and the ball criterion. In particular if \(j>i\) then \(j_*=2j-i\) must be strictly below \(L\). Indeed at or above \(L\) we have \(w\le 2j_*-L,\ r\le m\), giving \(j\le m/3\) and \(2j+i\ge m\), impossible. Thus \(w=2j-i,\ i_*=i\).

We check that the distances used here are visible in the
ordinary polynomials. In the cases \(j\le i\) one has
\(w\le j\), so \(2q-r=2(u-m)+4j-3w>0\).
For \(j>i\), the bound \(2j-i<L\) gives \(2j+i<m\).
Hence
\[
 2q-r=2(u-m)-2j+3i>(u-m)+(u-2m+4i)>0,
\]
where the last inequality uses \(u\ge m\) and \(u>2m-4i\).
Thus \(r-q<(r+1)/2\) in all cases.

Returning to \(j>i\), the first quadratic trace weight is exactly \(i<j\) since \(3i<r,\ i<2e_F\). The displacement \(r-q=\delta-2i\) must equal \(i\), giving \(\delta=3i\). Here and in what follows the trace comparison uses normalized monics of displacement \(r-q\), an odd weight, so the trace term attains it. When a trace weight is used below the ordinary cutoff it is independent of normalization, by Proposition~\ref{calc:255wh}.

For \(j=i,\ w<i\) we have \(2L+w=r\ge3i\), so \(L>i\).
Thus \(j_*\le i<L\) and Mackey gives \(i_*=j_*=w\).
As \(r>3w\), the first trace weight is exactly \(w\). Thus \(r-q=w\), or \(w=4i-\delta<i\). This is exactly the second deformation above with \(b=w\), reducing to a solved \(j'=w'<\delta/3\). For \(j=w\le i\) both trace weights are at least \(j\), so \(\delta-2j\ge j\). If strict and \(j<i\) this was proved by the induction. If strict and \(j=i\), put \(B_0=4i-\delta\). The
nonsplit inequality gives \(0<B_0<i\). We need only the
field count in the proof of Lemma~\ref{calcs:F3.14}, whose
statement assumes \(u<m\). Here \(i_*=i\),
\(r=2m-3i\), \(L_*=r-2i=2L-i\ge i\), and
\(q=u-i=L_*+B_0\). Proposition~\ref{calcs:F3.11} over
\(H\) applies at this distance since \(B_0\) is odd and
strictly below \(i\). The changing quadratic character
descends through the norm below break \(i\), giving a field
\(H_1/F\) of break \(i\) with
\(\Sw(\kappa_{H_1}\kappa_P)=B_0\).
Inducing the same line first to \(H_1\) gives
\(w'=B_0\), \(r'=2L+B_0\), \(q'=2L\).
Its second trace weight is at least \(B_0\), since the
first has weight \(B_0\) and the displacement is \(B_0\).
This is the second deformation of step~(1). This proves the claimed alternatives.

\proofstep{4}{Auxiliary fields and descent}\hypertarget{proofstep:6896836}{}  Use the preliminary-field argument in step~(1) of
Proposition~\ref{calcs:F3.16}. For \(j<i\), step~(1) here
gave \(w=j\), \(3j<\delta\) and the same two trace bounds.
For \(j=i\) and \(3i<\delta\), step~(3) supplies the line at
distance \(B_0<i\) from \(\kappa_P\), either directly or by
its second presentation. This line is invariant over the
field of the induced mark. Indeed all its conjugates agree
with \(\kappa_P\) above \(B_0\), so two distinct wild
characters would give a self-twist below \(j\). The extension
in step~(1) restricts to the very same self-twist over the
auxiliary field, by uniqueness. In the case \(j<i\) choose
an odd orbit on the nonzero least characters as in
Proposition~\ref{calcs:F3.16}. Its size is one or three.
In both cases the geometric minimum is unchanged in ground
numbering since tame extension keeps wild inertia and scales
all positive breaks by the ramification index. Only the degree argument is used.
The induction and the sign descent in that proposition are
for \(u<m\).

Thus after the cubic of a primitive mark if needed, at most a further tame cubic is needed before the proved actual-presentation assertion. The marked lifts are the actual ones by Proposition~\ref{calc:255vl}, Proposition~\ref{calc:255vt}, Proposition~\ref{calc:255wc}. For the remaining prime towers use Lemma~\ref{calcs:F1.30}. At a cubic step the individual powers are those of Proposition~\ref{calcs:F2.8}, Proposition~\ref{calc:255vw}: in a nonnormal cubic the unramified sign occurs on both sides at the minimum and disappears off it, because the Swan there is even and the test-label action in \eqref{eq:calculation-211} is principal or squared. We treat unramified quadratic inductions after the scalar descent.

Here is the odd-degree argument for the upper row, including
the case of a sign needed below. Write \(\Delta_F(Q)\) for
the arithmetic value divided by the compact one, or for the
quotient of two compact values with the same centre and
conductors. Take a scalar or a wild-irreducible quadratic \(Q\).
Suppose the marked lifts over a tame extension \(K/F\) of odd
degree \(n\) satisfy the power identity
\(\Delta_K(Q_K)=\Delta_F(Q)^n\), and
\(\Delta_K(Q_K\xi)\in\{1,-1\}\) for every tame character
\(\xi\) of finite odd order. We claim that
\[
 \Delta_F(Q)=\Delta_K(Q_K).
\]

Let \(\mu\) be a residue character of \(F^\times\), trivial
on \(\varpi_F\). Extend it to a tame \(\xi\) of \(K^\times\)
of odd order. Indeed extend it on residue units, then use
\(\varpi_F=u_K\varpi_K^{e(K/F)}\) to choose the uniformizer
value, taking a root of odd degree. This gives
\(\xi|_{F^\times}=\mu\), whereas the norm pullback restricts
to \(\mu^n\). For a Weil tensor \(X\) without wild invariants,
induction in dimension zero gives
\[
 \frac{w_K(X_K\xi^{-1})}{w_K(X_K)}
       =\frac{w_F(X\mu^{-1})}{w_F(X)} .
\]
Indeed \(\Ind_{W_K}^{W_F}(\xi^{-1}-1)-(\mu^{-1}-1)\)
is tame of rank zero and determinant one by transfer.
Apply \cite[Theorem~4.6]{DeligneHenniart} on each positive
slope with the trace additive character. The variation is
multiplicative in the tame twist by the same theorem applied
to \((\xi_1-1)(\xi_2-1)\), so it has odd order here.

The compact variation is the same over both fields as well.
In \eqref{calc:257b} the norm arguments embed and the
positive-height scalar root obeys the displayed identity.
At a minimizing quadratic the testing label in
\eqref{calc:262a} or \eqref{eq:calculation-210} changes by
evaluation at \(N_{E_Q/F}(f_\beta(\gamma_Q))\), with \(E_Q\)
the ordinary field of \(Q\). The embedded norm is the same
element of \(F^\times\). Outside the minimum the additional
testing argument in \eqref{eq:calculation-211} is principal.
The squared reference obeys the displayed identity, since
common wild constituents would make \(Q\) a tame translate
of the mark. Taking the two variations together gives
\[
 \frac{\Delta_F(Q\mu)}{\Delta_F(Q)}
 =\frac{\Delta_K(Q_K\xi)}{\Delta_K(Q_K)}=1 .
\]
Indeed the right quotient has odd order and is a sign.
This proves invariance even when \(n\) and
\(|k_F^\times|\) have common factors. Unramified variation cancels by the conductors.

The source has a totally ramified type. The test is a character
or has a totally ramified type, as in the proof of
Proposition~\ref{calcs:F2.20}. Apply the argument following
Lemma~\ref{lem:one-tower} to the quotient just shown to be
invariant under tame and unramified twists. It applies also
to two compact inverses with the same centre. Since
\(\Delta_F(Q)^n=\pm1\), its order divides both \(2n\)
and a power of two. Thus \(\Delta_F(Q)=\pm1\), whence
\(\Delta_F(Q)^n=\Delta_F(Q)\). This proves the claim
without imposing a normalization on any auxiliary mark.

We check the quantifier on \(\xi\) before descending the
auxiliary cubics. Start over the field \(K\) of the actual
presentation and impose the scaling congruence there, since
a ramified cubic reverses \(u\bmod4\). Fix any test \(A\)
over \(K\). Every tame translate \(A\xi\) has the same depth
and the same contacts, since \(\xi\) is trivial on wild
inertia. Include this depth along with the two inducing tables
in step~(1). In each of the two towers \(L_i/K\) of
Lemmas~\ref{calcs:F2.1} and~\ref{calcs:F1.30} the comparison
of step~(2) includes
\[
 A_{L_i}(\xi\circ N_{L_i/K}) .
\]
Indeed the leading-digit comparison treats all residue
characters in the working field, and unramified variation
cancels. Thus \(\Delta_K(A\xi)^{[L_i:K]}=1\) for both
coprime degrees. This proves equality for every \(A,\xi\)
over \(K\), including characters which do not descend to the
preceding field. Apply the odd-degree argument one cubic at
a time, taking an arbitrary test over the lower field at each
step. This proves the scalar and wild-irreducible comparisons over
every base in the strict range. Now let \(Q=\Ind_{F_2/F}\mu\)
with \(F_2/F\) unramified quadratic. The strict inequality
persists over \(F_2\). The lifted pair is the marked pair
there by Proposition~\ref{calcs:F2.26} for an induced mark
and step~(4) of Proposition~\ref{calcs:F2.20} for a primitive
one. The induction calculation of that step gives
\(\Delta_F(Q)=\Delta_{F_2}(\mu)=1\) by the scalar assertion
over \(F_2\), including every tame translate of \(\mu\).
This proves \eqref{eq:calculation-284} on the ground. Every other choice of mark has the same answer by the fixed-pair uniqueness and Proposition~\ref{calcs:F2.17}. In particular the signed inverse and separation on these inputs follow as in Proposition~\ref{calcs:F3.17}. The remaining equality \eqref{eq:calculation-285} is not covered by this induction.
\end{proof}

\begin{lemma}[The exterior discrepancy at the critical equality]\label{calcs:F4.3}\label{calc:255xg}
At the critical equality of Proposition~\ref{calc:255xf}, work over a field realizing the least geometric quadratic self-twist and an induced mark with \(L>R/2\), at the sufficiently large scales specified below. The exterior arithmetic-to-compact discrepancy is represented by one character \(\xi\) on \(\langle F^\times,b,U_D^2\rangle\), trivial on \(F^\times U_D^{d+2}\), where \(d=m-(\delta-3)/2\). At every quadratic of positive contact \(d\le S_F(T,Q)-m<m\), the signed quotient is \(\xi(g_Q(\beta))^{-1}\). The same character governs the scalar, unequal-depth and distinct-leading responses through their normalized polynomial arguments.
\end{lemma}
\begin{proof}
At the equality left in Proposition~\ref{calc:255xf} there is a deformation to the proved theorem, but the minimum changes. The following gives the signed specialization away from the moving ball. In particular it produces one character accounting simultaneously for every exterior discrepancy, including the scalar values. The two complementary tests in Proposition~\ref{calcs:F4.10}
will determine its remaining sign after this construction.

Work over a field realizing a least geometric quadratic self-twist \(H\) and an induced mark as in Proposition~\ref{calcs:F4.2}, with \(L>R/2\). We may use arbitrarily large further towers of Lemma~\ref{calc:255ve}. This assertion is local over the field realizing those data. When it is necessary to decrease a marking break to arrange \(L>R/2\), use the construction of Proposition~\ref{calc:255wh}: if \(R/2>L\) then \(i>\delta/2\) and \(\delta<R\), so a break just above \(\delta/2\) works. We keep a single such mark \(T\) fixed. Write \(J\) for the break of \(H\) in this proof, \(j=(u+1)/2\) for the compact recursive cutoff. The monics, valuations and symbols \(A,B,f,b,y,z\) are those of \eqref{calc:254a}.

After scaling take \(u=4a_0+1\). Write
\begin{equation*}
\fitmath{.987\linewidth}{v=(\delta-3)/2,\qquad d=m-v=2a_0+2,\qquad
       \delta'=\delta-2=2v+1,\qquad j'=d .}
\end{equation*}
In particular \(v\) is odd. We take \(c_0=\delta/3\ge13\)
and all strict initial margins sufficiently large, including
\(L-R/2\). Thus for \(p_H=m-c_0\) we have
\(p_H-(d+1)=(c_0-5)/2>0\). At the fixed-mark compact inverse \(\Pi\) there is a character \(\xi\) on
\begin{equation}\label{eq:calculation-287}
\fitmath{.86\linewidth}{\langle F^\times,b,U_D^2\rangle,\qquad D=F[b],
      \qquad \xi|_{F^\times U_D^{j'+2}}=1 ,}
\end{equation}
such that the quotient of the arithmetic by the compact signed value at every quadratic of positive contact
\(h=S_F(T,Q)-m\ge d,\ h<m\), in the dual convention, is
\begin{equation}\label{eq:calculation-288}
\fitmath{.86\linewidth}{\xi\big(g_Q(\beta)\big)^{-1}.}
\end{equation}
Here as always in Lemma~\ref{calc:255aw} use the normalized representative. The same rule holds for scalars and the unequal-depth and distinct-leading tests with their corresponding monics in \eqref{calc:257b}, \eqref{eq:calculation-211}. In particular this gives a common character before any squaring. We prove the claim in detail.

\proofstep{1}{Lowering the trace weight by two}\hypertarget{proofstep:6902954}{}  In \eqref{eq:calculation-285} the analysis there gives \(r-q=\min(i,J)=c_0\) and both residual trace weights at least \(c_0\). The possibility \(J=i,\ w<i\) has already been excluded at this equality. In the monic of \(V\) add a trace digit of weight \(c_0-2\) with a free residue coefficient \(s\). Keep \(U,H,\nu,T\) fixed. We use agreement with \(U\) above \((q+2)/2\) and extend regularly, retaining the original normalized label at zero. The required agreement follows from \eqref{eq:calculation-196} or the ordinary correction of Lemma~\ref{calc:255wq}; at zero the stronger agreement above \(q/2\) was available. For \(s\ne0\) the new \(V_s\) has least break \(c_0-2\) by Proposition~\ref{calcs:F2.32}, since this is below \(r/3\) and \(2v_H2\). It is induced from a quadratic descending below \(J\). Its inducing field differs from that of \(U\), whose least break is at least \(c_0\) by its presentation and Proposition~\ref{calcs:F2.32} (or the trace bound and \(c_0\le r/3\)). The displacement formula gives odd Swan
\(r+q+2=2r-c_0+2\) for \(V_sU^\vee\).

We spell out the slope argument for use also with the
varying mark below. Two quadratics of odd Swan \(r\)
induced from distinct least-break fields have tensor with
dual induced from a line over the compositum, by Mackey.
Each field has break at most \(r/3\), and so does the
product character. If the pair Swan \(S\) exceeds \(4r/3\),
some break exceeds \(r/3\). Above \(r/3\) the ramification
groups lie in the compositum subgroup, where the four lines
are conjugate. Normality gives the same last break on each,
so the tensor is pure of slope \(S/4\). This criterion applies
also after odd tame splitting, since all the bounds scale
and the positive ramification groups are unchanged up to
renumbering.

Here \(3J\le r,\ c_0\le J\), so \(2r-c_0+2>4r/3\).
In particular the tensor slope exceeds \(J\). More explicitly
the three quadratic breaks are \(e_U,e_U,c_0-2\), where
\(e_U\ge c_0\) is the least inducing break of \(U\).
The conductor--discriminant formula gives even Swan
\(r+q+2-2e_U-(c_0-2)\) for the inducing line.
Induction to \(F\) gives a pure tensor of Swan \(2m+u+2\)
and slope of denominator eight, hence irreducible even
on unramified restriction. Thus \(Y_s=\Ind_{H/F}(\nu V_s)\)
is irreducible with trivial unramified stabilizer. Its depth
is \(m/2\) since \(r/2<m-J\). The odd value at \(T\)
is the minimum by \eqref{calc:249a}, and the descended line
gives a self-twist of break \(c_0-2\). Since
\(3(c_0-2)<\delta-2,\)
the complete signed theorem Proposition~\ref{calcs:F4.2} holds at \(s\ne0\). There is no assertion of regularity of the value at \(T\) across zero.

Consider a fixed exterior test of \eqref{eq:calculation-288}.
Here \(p_H=m-c_0=R+c_0/2\), also when \(J>i\), and
\(r=2p_H-w\). Write \(U_Q=Q_H/\nu\).
The contact calculation of step~(5) of
Lemma~\ref{calcs:F3.15} applies directly at the two minima.
Indeed \(h\ge d=R+3/2\) exceeds both \(R\) and \(R+1\), so
induction and the exterior conductor give
\[
 S_H(V_s,U_Q)=2m+2h-4J=2r+2(h-p_H).
\]
For \(h<p_H\), the strict triangle rule gives
\(\Sw_H U_Q=m+p_H-2J=r\). A split input cannot have
this Swan, since unequal line heights are both at most
\(m-2J<r/2\). Its distance to \(V_s\) is
\(2h-w\ge q+3\), strictly above both changing distances
\(q,q+2\). Hence the leading displacement is fixed.
For \(h>p_H\), \(\Sw_H U_Q=r+h-p_H>r\).
At \(h=p_H\) it is at most \(r\), and equality forces distinct
leading squares by the displayed pair Swan. Thus one uses the
unequal-depth formulas or the single angular cell at distinct
leading terms. These calculations use the fixed leading norm of
\(V_s\), and give regular ratios across zero. For scalars and
other test depths use the dominating coefficient as in step~(2)
of Proposition~\ref{calcs:F4.2}.
The fixed reference squares in \eqref{eq:calculation-211} introduce no variable sign. These assertions include arbitrary shallow label changes at fixed displacement, and families of tests with fixed leading contacts. All uses of trace orthogonality below are at a fixed
scale over arbitrarily large residue fields as in
Lemma~\ref{calc:255xe}. We use only its coefficient extraction
and the specialization of bounded trace identities. Its
constant-conductor hypothesis for a whole signed table would
fail here. For a single exterior test fix the test first and
vary only \(s\), including at \(h=p_H\).
The free displacements used at a working scale have
\(h=d\) or \(d+1\), strictly below \(p_H\). This strict
upper bound persists for their embedded lifts.
Here \(S_F(Q,R_\lambda)=m+p_H\) for every
\(R_\lambda=\Ind_{H/F}(\nu/\lambda)\) with \(\Sw_H\lambda<r/2\),
by \eqref{eq:calculation-248} at \(T\) and strict comparison.
Thus Step~1 of Lemma~\ref{calcs:F2.24} recovers the residual
data jointly, using this fixed contact and
\(\det U_Q=(\det Q)_H\nu^{-2}\).
Indeed the displacement from \(R_1\) has order \(c_0\),
while \(m-h>c_0\) for both free probes. Hence
\(g_Q(G_1)\) has the same leading digit as \(g_T(G_1)\)
in the notation following \eqref{eq:calculation-248}.
This gives the leading norm digit also when \(J>i\).
The intermediate distance \(p_H=m-c_0\) is even, so we
retain the signed middle sum there.

For the final pair the two margins can be read directly.
Put \(q_h=S_H(V_s,U_Q)-r\). Then
\[
 \begin{array}{c|cc}
 h&d&d+1\\ \hline
 r-q_h=2(p_H-h)&c_0-3&c_0-5\\
 q_h-(q+2)&1&3
 \end{array}
\]
since \(r-q=c_0\). In particular \(q_h\) is odd, so
there is no middle sum in this last comparison. To check
uniformity, take two tests of the same contact \(h\)
with \(h'=S_F(Q,Q')-m<h\), as for lower label changes
or a fixed leading displacement. Since \(w<R<h\), the
triangle rule through \(T,T\kappa_H\) gives
\(S_F(Q,Q'\kappa_H)\le m+h\). Induction therefore gives
\[
 \begin{aligned}
 S_H(U_Q,U_{Q'})&=S_F(Q,Q')+S_F(Q,Q'\kappa_H)-4J\\
                &\le 2m+h'+h-4J< r+q_h .
 \end{aligned}
\]
Thus neither these changes nor the trace change of \(V_s\)
can alter the leading displacement of the final pair.
This argument fixes the leading digit separately for each
probe family. It never divides by the difference of two
test parameters.

\proofstep{2}{Generic polynomial from exterior probes}\hypertarget{proofstep:6905608}{}  In Lemma~\ref{calcs:E4.40} write \(C\) for the affine displacement (there denoted \(Q\)), \(z_C\) for the root of \(f-\varpi C\), and \(h=m-v_E C(z)\). Take \(h=d\). We have \(v<a=(m+1)/2\),
\(2v=\delta-3=\delta'-1\), and the two recursive cutoffs
are \(d-1,d\). In particular step~(1) of
Lemma~\ref{calcs:E4.40} applies at both conductors.
The normalized agreement is prescribed on grades \(>d/2\).
Multiplication by a test character trivial there leaves this
agreement unchanged, since the companion multiplier on those
grades differs from the test multiplier by an element of \(K_a\)
and the ordinary action on \(K_a\) is fixed. After division by the reference square the measured argument is
\begin{equation}\label{eq:calculation-289}
\fitmath{.86\linewidth}{1-\frac{(A+BC)(z_C)}{C(z_C)^2}.}
\end{equation}
The argument is principal. A character trivial on
\(U_{F[z_C]}^{d/2+1}\) reads its class modulo that subgroup.
All such characters are available, so by finite duality
we read the numerator modulo order \(2v+d/2+1\), since
\(v_{F[z_C]}C(z_C)=v\). The successive digit extractions
of Lemma~\ref{calcs:F4.1} are regular across zero.
Use Lemma~\ref{calcs:F1.21} to take displacements \(C_1,C_2\)
with distinct nonzero leading digits in grade \(v\).
The two measurements recover \(A,B\) through the orders
\begin{equation}\label{eq:calculation-290}
\fitmath{.86\linewidth}{2v+a_0+1,\qquad v+a_0+1.}
\end{equation}
Here is the inversion with the moving fields taken into
account. Denote by \([\,\cdot\,]_f\) the affine remainder,
and by \(B_1,C_{i,1}\) the linear coefficients. Transferring
the numerator back in the affine basis gives exactly
\[
 D_i=A+[BC_i]_f+\varpi B_1 C_{i,1} C_i .
\]
In fact \(f(z_{C_i})=\varpi C_i(z_{C_i})\). If
\(v_E B(z)=t\), the correction has order at least \(t+2v\),
whereas \([B(C_1-C_2)]_f\) has order \(t+v\).
Thus \(D_1-D_2\) determines the next digit of \(B\) by
division by the fixed leading difference. Subtract its
full contribution and repeat, then recover \(A\) from
\(D_1\). The same argument applies at any common positive
order in place of \(v\).

For clarity, the first undetermined orders in
\eqref{eq:calculation-290} are \(2v+a_0+2,v+a_0+2\).
For the deformed minimum the relative orders consequently
satisfy
\[
 t_A\ge a_0+1,\qquad t_B\ge a_0+3/2.
\]
Both bounds exceed \((u+2)/4=a_0+3/4\), so the last-column
grades \(-(u+2)+2t_A,-(u+2)+2t_B\) exceed \(-j'\).
Thus \eqref{eq:calculation-85} identifies the recursive
character as in Lemma~\ref{calc:255vc}, and any completion
presents the generic class by Proposition~\ref{calc:255ta}.
The vanishing conditions below the generic leading orders
persist at zero. At the original minimum subtract
\(\delta,\delta/2\) instead. This gives \(t_A\ge a_0-1\)
and \(t_B\ge a_0+1/2\). The strict bound \(u/4=a_0+1/4\)
therefore leaves precisely the two orders
\(2v+a_0+2,2v+a_0+3\) of \(A\) uncontrolled.

\proofstep{3}{Recovering the true specialization digits}\hypertarget{proofstep:6907346}{}  We use exterior inducing tests and a second scaling.
First at any such working scale the arithmetic shallow ratios at zero satisfy \eqref{eq:calculation-289} with the recovered digits for every fixed exterior displacement through the visible precision. To see this, use \eqref{eq:calculation-289} on the punctured line and specialize the ratios. At any order \(v_1\le v\) of positive displacement the visible orders for \(A,B\) are respectively
\begin{equation*}
\fitmath{.987\linewidth}{2v_1+\lfloor(m-v_1)/2\rfloor,\quad
                  v_1+\lfloor(m-v_1)/2\rfloor ,}
\end{equation*}
no larger than \eqref{eq:calculation-290}. No statement about a valuation label is used.

At this scale put \(h=d+1\), \(k=\lfloor h/2\rfloor=d/2\).
Take inductions from the marking field \(P\) at height
\(p=(h+L)/2>L\). Distinct inducing digits give pairwise
distance \(2p-L=h\) by Mackey. Thus they give distinct
displacement digits at order \(v-1\) by \eqref{calc:270d},
as in Lemma~\ref{calcs:F1.28}. Choose two nonzero digits
over the enlarged residue field. The conjugate ratio still
has height \(L\), since \(p-i<L\) by \(h<m\). Consequently
every further label change through \(k<L\) is induced
from \(P\) as well. Indeed the inducing changes through \(k\)
give pair distances at most \(k\), conjugation separates
the two branches at \(L\), and fixing the value on a ground
uniformizer leaves \(2(|k_F|-1)|k_F|^k\) choices on either
side, as in the count of Proposition~\ref{calcs:F1.20}.
Here \(k<L\) follows from the scaled margin \(L-R/2\).

The marked comparison therefore identifies the arithmetic
ratios at zero with the true compact ratios for both probes
and all these changes. Applying the inversion above with
\(v-1\) proves agreement of the recovered and true polynomials
through the respective orders
\begin{equation}\label{eq:calculation-291}
\fitmath{.86\linewidth}{2(v-1)+\lfloor(d+1)/2\rfloor,\quad
               v-1+\lfloor(d+1)/2\rfloor}
\end{equation}
respectively. This is a bounded loss from the original recursive precision.

Use Lemma~\ref{calcs:F2.1} to take a further tame tower
\(K/F\) with ramification index \(n\equiv1\bmod4,\ n\ge5\),
and odd total degree \(N\). Repeat the jump by two on
this scale. The new quantities are
\[
 v_n=nv+3(n-1)/2,\qquad d_n=nd-3(n-1)/2 .
\]
The two original probes of contact \(d\) now have contact
\(nd\) and order \(nv\). Their required orders are
\(2nv+nd/2,\ nv+nd/2\). Subtracting these from
\eqref{eq:calculation-291} on the new scale gives
\(9(n-1)/4-2,\ 3(n-1)/4-1\), respectively, both positive
since \(d_n\) is even. Here the true lifted presentation
is the embedded original by Proposition~\ref{calc:255tb}
and Lemma~\ref{calcs:F1.30}.

We check the normalization at the lifted probes explicitly.
Write \(I\) for the affine identification \(z\mapsto z_C\),
extended over \(K\). It also identifies the rescaled bases
since both uniformizers are multiplied by the same factor.
For \(x\in EK\) of grade \(l>nd/2\), put
\[
 t=\Tr_{EK/E}x,\qquad
 W=N_{EK/E}(1+x)-1-t .
\]
On the other field the trace is \(It\), and write \(W_C\)
for the analogous remainder at \(Ix\). The term \(t\)
has ground grade \(>d/2\), while \(W,W_C\) have ground
grades \(>d\), hence are ordinary. After removing the raw
linear trace, the normalized norm pullback is therefore
the ground normalized law at \(t\) times
\[
 \psi_F\bigl(\Tr_{E/F}(\gamma W/(1+t))\bigr)
\]
and likewise at \(It\). The ground normalized laws agree.
Each term of \(W\) contains at least two conjugate
increments. Replacing products by their affine transfers
gains \(nv\) relative grades by the two quadratic equations.
The same estimate holds for the inverse unit by expansion,
and for the trace by the linear coefficient of the monic.
Thus after multiplication by the respective coefficients
of order \(-nm\), the trace error has positive doubled
ground order over \(K\), since \(2l+nv>nm\).
The two correction factors agree. This verifies
the law above \(nd/2\), the threshold for these probes.
A free label change through \(d/2\) pulls back to one
through \(nd/2\), because the norm sends higher units
to higher ground units.

Now apply the specialized \eqref{eq:calculation-289} at
\(v_1=nv\le v_n\). The two positive surpluses show that
replacing the recovered coefficients there by the true
ones does not change any of the lifted ratios. Thus the
lifted arithmetic and true compact shallow ratios coincide. They are the \(N\)-th powers
of the ground ratios by Proposition~\ref{calc:255tb} and
Lemma~\ref{calcs:F5.3}. Both ground ratios have two-power
order by \eqref{eq:calculation-289} and its specialization,
so they already agree. Inverting at the two original probes
now proves \eqref{eq:calculation-290} for the true
presentation at zero. The remaining tails may be fixed to
their true values there, including the two indicated digits
of \(A\), without changing the generic type by the bounds at the
deformed minimum.

\proofstep{4}{Character recovery across the vanishing digit}\hypertarget{proofstep:6910368}{}  In the common four-dimensional algebra use the weights
\(0,\ 2,\ 2v+1,\ 2v+3\)
on \(1,b,y,by\), with ground step four. Write \(\mathcal{L}^n\) for the corresponding lattice. Multiplication preserves the filtration even at zero by the equations in \eqref{calc:254a}. For example \(b^2\) differs from its quadratic expression by \(\varpi y\), and \(y^2=A(b)+B(b)y\) has weight at least \(4v+2\). At zero the actual orders of the last two basis elements increase by two. Thus \(1+\mathcal{L}^1\) specializes to \(U_D^2\): the affine increments have positive even order, and the other increments have odd order at least three.

We explain the choice of test labels in this calculation.
Write \(z_C\) for the root of \(f-\varpi C\) and put
\(\gamma_C=\varpi^{-a}z_C\). We use displacements of order
\(v\) and \(v-1\), of contacts \(d\) and \(d+1\), respectively.
In both cases we can prescribe the normalized law of the mark
from grade \(d/2+1\), since \(d+2+v-1=m+1\).
For displacements of order \(v\) with a common leading digit
we can also prescribe a common normalized law at grade \(d/2\).
Indeed, choose one such displacement \(C_*\) and its label.
For \(x_C=x_0+x_1z_C\) of order at least \(d/2\), set
\[
 \chi_C(1+x_C)=\chi_{C_*}(1+x_{C_*})
  \psi_F\bigl(\Tr(\gamma_C x_C)-\Tr(\gamma_{C_*}x_{C_*})\bigr).
\]
Here each trace is taken in the indicated field. The two
normalized laws have the same polar by
\eqref{eq:calculation-196}, since \(d\ge a\) and
\(d+v+1>m\). More explicitly the error of affine transfer
in a product of two such increments has order at least
\(d+v+1\), so the ordinary character kills it. This proves
multiplicativity. Extend on the lower grades by
Lemma~\ref{calcs:F1.21}, prescribing the chosen label at
\(C_*\). Use this one family for both entries of a ratio.
Thus the labels agree when the displacements coincide.
The construction involves no inverse of their difference.

Solve for the action at \(\varpi^{-m}(y-C(b))\) by
Lemma~\ref{calcs:E4.40}, using the arithmetic values in place
of the compact values and the recovered polynomial.
The right hand side is regular across zero. In particular
\eqref{eq:calculation-289} stays principal. The untwisted
standard in \eqref{calc:257b} gives the action at \(\beta\)
and hence at \(b=\varpi^a\beta\). Its arithmetic value was
included among the exterior values in step~(1).

We show directly that these data and the centre determine
the action on \(1+\mathcal L^1\). Put
\[
 C_0=\varpi^{(v-1)/2}b,\qquad C_1=\varpi^{(v-1)/2},
 \qquad Z=y/C_0 .
\]
In the filtration just defined \(Z\) has weight one and
\(y/C_1\) has weight three. Dividing \(y-a' C_0\) by
\(-a' C_0\) gives \(1-Z/a'\). Varying the ground unit \(a'\)
gives all nonzero first digits.

Let \(l\ge2\) be even and choose an affine monomial \(X\)
of weight \(l\) with any prescribed nonzero leading digit.
Reduce \(C_i X\) modulo \(f\) to an affine expression
\(\Delta_i\), for \(i=0,1\). Since \(f(b)=\varpi y\),
\[
 \Delta_i/C_i\equiv X\pmod{\mathcal L^{l+2v+1}}.
\]
Indeed only the product of two linear terms incurs an error,
and replacing \(b^2\) by \(b^2-\varpi y\) gains \(2v+1\)
grades. Both \(C_i+\Delta_i\) and \(C_i\) have the same
leading digit. Their arguments give the quotient
\[
 E_i=\frac{y-C_i-\Delta_i}{y-C_i}
     =1+\frac{\Delta_i/C_i}{1-y/C_i}.
\]
Consequently
\[
 E_0\equiv1+X\pmod{\mathcal L^{l+1}},\qquad
 E_0/E_1\equiv1+XZ\pmod{\mathcal L^{l+2}} .
\]
The two leading products run through grades \(l,l+1\).
Only the nonzero residue of \(b^2/\varpi\) is used, so the
calculation holds also when the first digit of \(y^2\)
vanishes and when the residue field has two elements.
Over a larger residue field we may alternatively use two
centres \(a'C_0,a''C_0\) of the same contact with distinct
residues of \(a',a''\). Replacing \(\Delta_0\) by the
corresponding multiples gives the odd digit
\((1/a'-1/a'')XZ\).

Successive cancellation gives the principal values through
any fixed precision. Zero correction digits are allowed by
taking \(X=0\). All higher corrections are regular in the
parameters, since \(b^2/\varpi\) has fixed nonzero residue
and the remaining inverses are of principal units.

For the group relations it suffices to test multiplicativity
on \(1+\mathcal L^1\), its intersection \(U_F^1\) with the
centre, and the relation for \(b^2/\varpi\) after its fixed
residue is removed. Indeed the valuation of \(b\) is two,
and the ground valuation step is four. For the recursive
law use the identification
\((1,z,Y,zY)\mapsto(1,b,y,by)\) in \eqref{calc:255a}.
In these coordinates the norm and the two multiplication
matrices are polynomial in the structure constants.
The denominators \(z,f'(z)\) are fixed. At zero the
weights of \(Y,zY\) and \(y,by\) rise by two, while the
affine weights are unchanged. In particular
\[
 U_D^{j'+2}\ \subset\ 1+\mathcal L^{j'}
       \ \subset\ U_D^{j'}\ \subset\ U_D^j
       \qquad\text{at zero}.
\]
Thus the specialization on this lattice is the actual
recursive prescription. For each relation the first
input digits are fixed, adding under products, and all
higher corrections are regular. The relations specialize
by Lemma~\ref{calcs:F2.24} as in Lemma~\ref{calcs:F4.1}.

All the exterior arguments of \eqref{eq:calculation-288}, after removing ground powers, residue and possibly \(b\), belong to this filtered unit group. Indeed for the positive contacts this follows from \(v_E C\le v\); in the other formulas the leading affine or ground term dominates and \(\varpi y\) in \(b^2\) gains \(2v+1\). Thus \eqref{eq:calculation-211} and \eqref{calc:257b} with the recovered action specialize at these tests too. The quotient of that action by the true field label at zero gives \eqref{eq:calculation-287}, \eqref{eq:calculation-288}, since \(U_D^{j'+2}\subset1+\mathcal{L}^{j'}\). This proves the assertion over the sufficiently large residue extensions in the argument. For any fixed working field use arbitrarily large odd prime unramified degrees and Lemma~\ref{calcs:F5.3}, Lemma~\ref{calcs:F1.30}: every relation on embedded arguments has the corresponding odd power in the extension and hence holds by coprime degrees. The two contacts used above generate the required group over
the working field itself. The two distinct nonzero digits in
step~(2) are needed only over the enlarged residue fields.
This proves the assertion.
\end{proof}

\subsection{Selection of the principal character}

\begin{lemma}[The principal ambiguity of the exterior character]\label{calcs:F4.4}\label{calc:255xh}
In Lemma~\ref{calc:255xg} put \(B_0=u-2L=4i-\delta\). Take a sufficiently large working scale so that \(B_0>1\). On \(U_D^2\) there are at most two possibilities for the discrepancy character in \eqref{eq:calculation-287}. If nontrivial it is quadratic of exact last grade \(B_0\). In fact the other possibility is the change of the compact principal label from \(\Pi\) to \(\Pi\kappa_P\), where \(P\) is the inducing field of the mark. We make no assertion here about the choice between these possibilities, or about a remaining valuation sign.
\end{lemma}
\begin{proof}
\proofstep{1}{Norm and last grade}\hypertarget{proofstep:6915147}{}  The character in Lemma~\ref{calcs:F4.3} kills all ratios of the arguments \eqref{eq:calculation-288} for exterior inducing tests from \(P\) by the marked comparison. The proof will use just this fact and compatibility on going to the further prime towers Lemma~\ref{calc:255ve} preserving \(u\equiv1\bmod4\). On taking such a tower with ramification degree \(n\), take the embedded presentation at zero in Lemma~\ref{calcs:F4.3}. The new character is invariant under the tower group: its values on the generating ratios, centre and the additional argument for \(b\) are prescribed by invariant comparisons. On old \(U_D^2\) it is the degree power, by the same generators, Proposition~\ref{calc:255tb}, Lemma~\ref{calcs:F1.30} and the arithmetic power rule. Hence on \(U_{D_{\rm new}}^{n+1}\) it is precisely the norm lift. Indeed the norm of an increment of grade strictly above \(n\) lies in old \(U_D^2\), and multiplication over the group gives the assertion after raising to an odd power, injective on principal characters. This argument applies to a succession of prime towers, or use one step and its normal subgroup for the tame inertia. For arbitrarily large \(n\equiv1\bmod4\) use
Lemma~\ref{calcs:F2.1} after the marking field and the field of
the least self-twist have been fixed. Two successive prime
ramification indices congruent to three modulo four suffice.

Suppose the old last grade is \(T\ge 2\), necessarily \(\le j'+1\) by Lemma~\ref{calcs:F4.3}. Write \(T_0=nT\) and use scaled letters for the other quantities. Near \(T_0\) there is a useful simplification. In an increment of order \(\ge T_0-15\), with \(n>30\) and \(T_0\) large, the norm character sees only the digit at \(T_0\) in the scaled basis of Lemma~\ref{calcs:F5.3}. More precisely retain the old basis \(1,b,y,by\) and the new uniformizer with \(n\)-th power the old one. Products of two increments are too deep, and the inertia trace kills every term with uniformizer exponent not divisible by \(n\). The four weights of that old basis are multiples of \(n\) at this scale. Since \(2(T_0-15)>T_0\) and \(4\) is invertible modulo \(n\), a surviving weight in \([T_0-15,T_0]\) must be a multiple of \(n\), hence \(T_0\). Tracing the remaining residue digit to the original residue field gives the asserted rule and surjectivity. The same rule holds for any fixed bounded number in place of 15. This use of the norm lift avoids an assumption that all the nearby lower digits of an arbitrary character vanish.

\proofstep{2}{Label ratios at one exterior centre}\hypertarget{proofstep:6917992}{}  We use an induction from \(P\) of odd distance \(h=(u+5)/2=d+1\) from \(T\), and normalized displacement \(C\) in Lemma~\ref{calc:255aw}. Its argument, up to a ground factor, is \(y-C(b)\). By \eqref{eq:calculation-214} with the agreement threshold \(h/2\), \(C\) is a scalar to any fixed bounded relative precision: the inducing height is \((h+L)/2\), and \(h-L\) grows. The same estimate follows by restricting the normalized law to the ground units. The increment \(y/C\) has grade 5. The conjugate
ratio at this centre still has height \(L\). Indeed the
inducing change contributes at most
\((h+L)/2-i<L\), since \(h<m\). Thus the distance and
same-field counts can be used about this centre as well.
Change the induction at the centre to another at distance \(s<h\) from it, with displacement difference \(\Delta\). The ratio of arguments is
\begin{equation}\label{eq:calculation-292}
\fitmath{.86\linewidth}{1+\frac{\Delta(b)}{C(b)}\frac1{1-y/C(b)}.}
\end{equation}
Write \(t=2(h-s)\) for the grade of \(\Delta/C\).
For \(s>h/2\), all leading digits occur for \(s<L\)
or for odd \(s>L\), as in \eqref{eq:calculation-213}.
In the latter case use height \(p=(s+L)/2\) on \(P\).
For \(s<L\) we need to prescribe a pure affine monomial,
including its higher digits. Here is the count at this centre.
With \(Q_0\) the residue cardinality, fixing the determinant
on a uniformizer leaves \(2(Q_0-1)Q_0^s\) inducing changes
through \(s\), distinct since conjugation has height \(L\).
For \(a_*=(m+1)/2\) and \(s\ge a_*\) the compact ball has
at most \(Q_0^{s+1-a_*}\) polynomial classes (orders
\(m-s\) through \(a_*-1\)) with \(2(Q_0-1)Q_0^{a_*-1}\)
labels each. For \(s<a_*\) there is one ordinary group
and the changes are labels through \(s\), by
\eqref{calc:268b}. Thus all these tests come from \(P\).
Prescribe the polynomial with the chosen \(\Delta\) and
normalize the label above \(h/2\). Its distance from the
centre is at most \(s\), by \eqref{calc:270d} in different
ordinary groups and the pairing of \eqref{eq:calculation-196}
in the common group for \(s>h/2\). For \(s\le h/2\) keep
the test itself. The change at order \(m-s\) is ordinary
and its pairing is trivial above \(h/2\).

In the following choices \(0<t\le T_0\), and \(s>0\)
since \(T\le j'+1\) in old units. The identity
\[
 2(s-L)=B_0-T_0+5+(T_0-t)
\]
locates the two ranges. When \(B_0\ne T_0\) the absolute
difference is at least \(n\), while \(0\le T_0-t\le15\).

If \(T_0>B_0\), take \(t=T_0\) for \(T_0\) even and \(t=T_0-5\) for \(T_0\) odd. Then \(s=h-t/2<L\) with growing gap. We use the just described pure affine monomial of relative grade \(t\). In \eqref{eq:calculation-292} the digit at \(T_0\) is arbitrary, coming from the zeroth or first power of \(y/C\). Affine monomials here are even in quartic grades; their further scalar digits gain four. The leading rule for a product involving \(b^2\) is scalar to every fixed bounded precision by the scaled quadratic equation. This contradicts the norm test.

If \(T_0<B_0\), take \(a\in\{0,1,2,3\}\) with \(t=T_0-5a\) divisible by four. Then \(s=h-t/2>L\) with growing gap and \(s\) is odd. We use inducing height \(p=(s+L)/2\). Here \(s>h/2\) with growing gap by \(L>R/2\). The numerator is scalar through the required precision by the determinant bound \(s-p\) in quadratic orders. Only the power \(a\) can contribute at \(T_0\): the other exponents \(0\le l<a\) have \(5(a-l)\) not divisible by four. The leading products \(1,y,y^2,y^3\) are nonzero monomials in separate grade classes, since at the scaled special point \(y^2\) is a scalar multiple of \(b\) to every fixed bounded relative precision, by \eqref{calc:254a} and odd \(\delta\). This again gives arbitrary digits. Both strict possibilities are excluded.

\proofstep{3}{The two digits at the collision}\hypertarget{proofstep:6920775}{}  Now \(T_0=B_0\equiv3\bmod4\). We use \(t=T_0-15\) as in the second argument. Thus \(s=L+10,\ p=L+5\). For a variation of the inducing line with top additive digit \(z_0\) at height \(p\), the leading scalar digit of \(\Delta/C\) is \(c z_0^2\) at grade \(t\), and its first linear digit is \(c' z_0\) at grade \(t+10\), for nonzero constants \(c,c'\) independent of \(z_0\).

Write \(\Delta=\Delta_0+\Delta_1 X\).
On ground increments of doubled order \(>h/2\) the
normalized laws agree. The raw trace difference is
\(\varpi^{1-a_*}\Delta_1\) and its character is the
restriction of the inducing change. Here \(p>h/2\)
and \(p\) is even. The ground grade \(p/2\) maps onto
the grade \(p\) residue line in \(P\). Hence for \(z_0\ne0\)
\[
 v_F(\varpi^{1-a_*}\Delta_1)=-p/2,\qquad
 v_E(\Delta_1 z)=m-p .
\]
The leading coefficient is a fixed nonzero multiple of
\(z_0\). Subtracting \(m-s\) and doubling gives the
delay \(2(s-p)=10\) in quartic grades.

For \(s\ge a_*\) let \(X_0\) be the raw coefficient change
divided by the raw coefficient at the centre. Its order in
\(P\) is \(m-i-p\), with leading digit proportional to
\(z_0\). The relative norm change of Lemma~\ref{calc:255uu}
is \(N X_0+\Tr X_0\). In doubled ground orders,
\[
 2v_F(N X_0)=2(m-i-p)=m-s,\qquad
 2v_F(\Tr X_0)\ge
 2\lfloor(m-p+1)/2\rfloor\ge m-p>m-s ,
\]
by the different of exponent \(i+1\). This gives the
square digit before any ordinary ambiguity since
\(m-s<a_*\). When \(s<a_*\), put the two tests at a common ordinary coefficient. Their quotient label has height \(s\), and its top digit is a fixed nonzero multiple of the leading normalized displacement digit by the last-column pairing of \eqref{eq:calculation-196}. To read that digit, twist one member of the quadratic pair by all tame ground lines. In \eqref{calc:268b} the changing part of the tame argument is the residue norm of the Tate coefficient of the quotient label, hence the square of its top digit up to a fixed factor. In Mackey the two characters on \(P\) both have height \(p>L\), and their top digits are fixed nonzero multiples of \(z_0\), since the conjugate height at the centre is \(L\). Their two residue norms give a fixed factor times \(z_0^4\). Comparing with one fixed nonzero variation removes all normalizations including the valuation actions. The residue square is bijective. This proves the assertion in the common ordinary group as well.

The digit at \(T_0\) in \eqref{eq:calculation-292} now has the form
\(c_2 z_0^2+c_1 z_0,\qquad c_1 c_2\ne0 .\)
Indeed the scalar and linear terms in the expansion of
\eqref{eq:calculation-292} can reach the last grade only if
\(4j+5l=15\) and \(4j+5l=5\), respectively, with \(j,l\ge0\).
The only pairs are \((0,3),(0,1)\). Both products lie in
the same residue line since \(y^3\) leads with \(by\).
The binary linear map has kernel \(\{0,c_1/c_2\}\), hence
image of codimension one. Its annihilator has order two.
The norm onto the old top residue line is surjective by
Step~1, so pullback is injective on its characters.
For two choices use a common tower. If their top
characters agree, the quotient still satisfies the inducing
comparisons and the norm rule, and a lower last grade
\(\ge2\) was excluded in Step~2. The square is excluded
in the same way. This proves the asserted bound on
\(U_D^2\).

\proofstep{4}{Realizing the exterior quadratic twist}\hypertarget{proofstep:6923555}{}  The marked inverse of \(Y\kappa_P\) is \(\Pi\kappa_P\) by Proposition~\ref{calc:255vy}, with the very same mark. Its responses at all tests induced from \(P\) agree with those of \(\Pi\). It has the same centre. By the two exterior inducing probes used in \eqref{eq:calculation-291}, followed by scaling, its recursive coefficients agree with those of \(\Pi\) to the required precision. Indeed the lifted twist is again trivial on tests
induced from the lifted \(P\). Use the same recursively
normalized mark for both classes. At scale \(n\), the
orders read by \eqref{eq:calculation-291} are
\[
 n(\delta+u/4)-17/4,\qquad n(\delta/2+u/4)-7/4 .
\]
These follow by inserting \(v_n=(n\delta-3)/2\) and
\(d_n=(nu+3)/2\). A ground difference violating either
strict bound is at least \(1/4\) below the corresponding
unscaled cutoff by integrality. Its order scales by \(n\),
so for \(n>17\) it would be detected. Present them at the same coefficient by Proposition~\ref{calc:255ta}. Their label ratio satisfies the norm and annihilation tests just proved, by Lemma~\ref{calcs:F5.3}, Proposition~\ref{calc:255vv} and the exterior integral. It cannot be trivial on all principal units: the classes would be unramified translates, so the corresponding Weil inputs would be as well by the two-sided marked map. On wild inertia this would give the self-twist \(\kappa_P\) of \(Y\), impossible because \(Y_P/\chi\) is wild-irreducible of odd Swan by \eqref{calc:253c}. In fact the last principal grade of this ratio cannot be one.
In a further tower of step~(1) with ramification index \(n>1\)
the full ratio lifts by norm, so a last grade one would become
\(n\), by tame restriction. The inducing comparisons still hold
there. Step~(2) rules out the grade \(n\) since the new collision
grade is \(nB_0>n\). Thus the restriction to \(U_D^2\) is
already the unique nonidentity alternative above. The exterior inducing tests alone cannot select the correct alternative.
\end{proof}

\begin{lemma}[Selection of the principal action by the test trace]\label{calcs:F4.5}\label{calc:255xi}
Suppose \(m>4e_F,\ m>3i,\ \delta=3i,\ L=m-2i,\ m\le u\). Work with an actual presentation of Proposition~\ref{calc:255xf} with \(J=w=i\) over the field where both it and the induced mark are defined. Then at the scales of Lemma~\ref{calc:255xg} the exterior character \eqref{eq:calculation-287} is trivial on \(U_D^2\).
\end{lemma}
\begin{proof}
We give the argument for the signed assertion, including how to compute the relevant quantity regularly without selecting a varying inducing field. The proof does not take a square root of a comparison of roots.

Here \(R=L+i/2,\ L>R/2,\ r=2m-3i=u,\ q=2L,\ p_H=m-i\). All strictly positive margins can be assumed large. Write \(a=(m+1)/2\), and measure the trace digit of the compact uniformizer of \(T\) by
\begin{equation*}
\fitmath{.987\linewidth}{\tau=\overline{\varpi^{-(i+1)/2}\Tr z},
               \qquad n_0=\overline{Nz/\varpi}.}
\end{equation*}
We shall vary \(\tau\) keeping the norm fixed. The crucial point is that the leading field change at distance \(L\) detects the inverse square of this digit.

\proofstep{1}{The missing digit from a single inducing field}\hypertarget{proofstep:6926250}{}  At a nonzero \(\tau\) the least inducing break is \(i\) by Proposition~\ref{calc:255wh}, since \(i<m/3,\ i<2e_F\). We use the normalized displacement \(C\) in \(f_C=f-\varpi C\) at distance at most \(L\), with the label transported above \(R/2\) as in Proposition~\ref{calc:255ta}, Lemma~\ref{calc:255uu}. Set \(x\) equal to the digit of \(C(z)\) at order \(m-L=2i\), in units of \(\varpi^i\). The changes induced from \(P\) include every digit of the form
\begin{equation}\label{eq:calculation-293}
\fitmath{.86\linewidth}{x=c\,z_0(z_0+c'\tau),}
\end{equation}
where \(z_0\) runs over the residue field and \(c,c'\) are nonzero and independent of \(\tau\). Using both \(P\) and its unramified companion gives every
digit, by the endpoint count in Step~3 of
Proposition~\ref{calcs:F1.20}, applied in the upper range in
Step~1 of Proposition~\ref{calc:255vd}.

For the first assertion let \(B\) be the raw coefficient of the inducing line and \(b_P=\varpi^a B\). Its norm and trace digits are \(n_0,\tau\): the determinant correction from the quadratic character has weight at least \(L>i\), and the ordinary ambiguity has weight at least \(a>i\), as in Proposition~\ref{calcs:F2.32}. Change the line at height \(L\) by a character with raw coefficient
\begin{equation*}
\fitmath{.987\linewidth}{D_1=B X,\qquad
               X=[z_0]\varpi^{(i-1)/2} b_P .}
\end{equation*}
Here the raw trace additive character on \(P\) has shift \(i\), so \(v_P D_1=-m+i=-L-i\). The ratio of the conjugate inducing lines has raw coefficient to leading order \(B-\bar B\): on increments of order \(L\) the ratio is evaluated on a norm-one difference of order at least \(L+i=m-i\), where the original line is ordinary. Thus the two Mackey leading coefficients are \(D_1\) and \(D_1+B-\bar B\), up to an irrelevant sign or conjugation. The leading digit of \((B-\bar B)/B\) in the units used for \(X\) is \(\tau/n_0\), since \(i<2e_F\). Away from the two zeros both heights are \(L\), hence the distance is \(L\).

If \(L\ge a\), the ordinary norm change divided by \(NB\) is \(NX+\Tr X\), with digit \(n_0 z_0^2+\tau z_0\) at order \(i\). This gives \eqref{eq:calculation-293} by Lemma~\ref{calcs:F1.21}. If \(L<a\), twist the moving member of the pair by arbitrary tame ground lines. By Mackey and the rank-one leading twisting law, the tame argument, after removing its fixed uniformizer power, has digit a fixed multiple of \((z_0(z_0+\tau/n_0))^2\). Indeed the raw additive character is the trace from \(F\) and the two raw coefficient norms are being multiplied. No separate choice of a different generator enters this product. In the common ordinary group use \eqref{calc:268b}, with the fixed member second. The tame change acts at the compact coefficient and on the Tate root of the quotient label. The compact leading norm is fixed. The quotient label has leading coefficient given by the normalized last-column pairing \(-C(z)/(\varpi^{a-1}z)\) at \(\psi_E^\circ\), by \eqref{eq:calculation-196}. Its residue norm is a fixed multiple of \(x^2\). In both expressions the varying test is twisted in the same direction, so comparison of the two leading arguments and bijectivity of squaring gives \eqref{eq:calculation-293}. The constants here use only \(n_0\) and the fixed normalizations. The zero digit is furnished by no change. This argument also shows why computing only the heights, without the coefficient of the trace term, would lose the required information.

\proofstep{2}{A family through trace zero}\hypertarget{proofstep:6929694}{}  Change that one trace digit of \(T\), extending its label regularly as in Lemma~\ref{calc:255wa}. Keep \(H,\nu\) fixed. We can omit a single nonzero value \(\tau_H\) from the parameter line. Indeed \(R_1=\Ind_H\nu\) has least break \(i\), since \(m>3i\), hence trace digit \(\tau_H\ne0\). The original distance \(p_H=m-i\) means precisely a difference at the trace digit, there being no smaller displacement. For \(R_\lambda\) of Lemma~\ref{calcs:F2.24} put
\(a_\lambda=h(\lambda)<r/2\). Mackey gives
\[
 S_F(R_1,R_\lambda)-m
 \le a_\lambda+\max(a_\lambda,L)-L<p_H .
\]
Indeed \(L<p_H,\ r-L=p_H\). Thus all of these probes
have the same leading trace digit as \(R_1\), including the
probes used to recover principal labels. Thus the probe calculations for the moving \(U=T_H/\nu\) are regular also at \(\tau=0\). To be precise, the argument of \eqref{eq:calculation-248} works over the ring of perfected polynomials with \(\tau-\tau_H\) inverted. The leading displacement for those probes is a fixed
multiple of \(\tau-\tau_H\).

Here is the precise unit needed in the recovery. Fix a reference
digit \(\tau_*\ne0,\tau_H\), put
\(\ell_\tau=(\tau-\tau_H)/(\tau_*-\tau_H)\), and let \(N_\tau\)
be the ordinary coefficient norm of \(U_\tau=T_{\tau,H}/\nu\).
Then
\[
             \overline{N_\tau/N_{\tau_*}}=\ell_\tau .
\]
Indeed take \(\lambda=\alpha\circ N_{H/F}\) for every tame
ground character \(\alpha\). Thus \(R_\lambda=R_1\alpha^{-1}\).
Divide \eqref{eq:calculation-248} by its untwisted version and
then by the same quotient at \(\tau_*\). Over \(H\),
\eqref{calc:287c} gives \(\lambda(N_\tau/N_{\tau_*})^{-1}\).
On the ground, \eqref{eq:calculation-89} gives
\(\alpha(\ell_\tau^2)^{-1}\): the argument at the second
coefficient is the first monic there, and its leading displacement
at odd weight \(i\) changes by \(\ell_\tau\). Its residue norm
squares that digit, just as \(N_{H/F}\) squares the leading
residue on the other side. Tame duality and injectivity of
squaring give the assertion, including \(\tau=0\).

To recover the remaining norm digits take the principal
probes with trivial residue and valuation actions as in
Lemma~\ref{calcs:F2.24}. Divide the norm by its uniformizer
power and the Teichm\"uller lift of the leading digit just
computed. Successive extraction now concerns a principal unit
and the only additional inverse is that of \(\ell_\tau\).
In the formula there for the principal label, the denominator
\(x_0+x_1\Tr z\) for a principal unit \(x_0+x_1z\) of
the residual quadratic has residue one. Thus this recovery
requires no inverse of the trace digit. For the angular calculation in Lemma~\ref{calc:255xb}
write the residue polar as
\((-1)^{\Tr_{k_F/\mathbb F_2}(\rho_\tau xy)}\).
In the probes against \(R_\lambda\) the leading displacement
is a unit on \(\tau\ne\tau_H\), and the two leading
uniformizer norms are fixed. Hence \(\rho_\tau\) and its
inverse are regular there. Replace the residue variable in
each sum by \(\rho_\tau^{-1/2}x\). This permutes the residue
field and makes the polar independent of \(\tau\).
The translation in Step~1 of Lemma~\ref{calcs:F2.24}
then gives the signed ratio. The inverse square root uses
only inverse Frobenius on a unit, also at \(\tau=0\). Take trivial tame actions by Proposition~\ref{calc:255vy}, adjusting \(\nu\) separately. Thus there is no evaluation of a nontrivial varying residue character needed in the regular phases. Irreducibility of \(U\) follows as in Proposition~\ref{calc:255xc} from the odd Swan and the distance to \(R_1\), or from the fact that \(T\) is not fixed by \(\kappa_H\).

Keep the normalized monic difference of \(V\) from \(U\) fixed, of weight \(i\), and the normalized agreement above \(L\), with regular extension and the given specialization. The tensor is an actual nonsplit input throughout. For \(\tau\ne0\), the first inducing field over \(H\) has break \(i\) by the distinct leading trace digits and Mackey. More explicitly the quadratic line of break \(i\) is determined at the top by \eqref{eq:calculation-293} or by the quadratic uniformizer equation: equality of its leading character for two fields with the same norm digit forces equality of their nonzero trace digits. Indeed the norm at grade \(i\) is the additive polynomial \(n_0 z_0^2+\tau z_0\) computed above, whose image determines \(\tau\). The second field cannot be the same by the even distance \(2L>r-2i\). At \(\tau=0\) the least break of the mark is strictly greater than \(i\) by Proposition~\ref{calcs:F2.32}, so the first residual trace weight exceeds \(i\) and the second is exactly \(i\). For this assertion one can first split a primitive mark tamely: the first field has break \(2i_T-i>i\) and conjugate height \(2(m-2i_T)-i>i\) for \(i_T\le m/3\). Thus the two residual fields are again different. Choose least-break fields after odd tame splitting if
needed, including for a primitive second quadratic. The
same-field obstruction just used persists under this scaling.
Since \(r=2L+i,\ q=2L\) and \(L>i\),
\[
 r+q=2r-i>4r/3,\qquad r/3>i .
\]
Step~(1) of Lemma~\ref{calcs:F4.3} thus gives a pure tensor
of slope above \(i\), also at trace zero. The odd Swan after
induction gives the claimed minimum and irreducibility. In particular the fixed positive distances to \(V\) and the regularity calculation of Proposition~\ref{calcs:F4.2} apply on the whole line under consideration. Only the orders \(h\le L\) and exterior orders within a bounded distance above \(R\) will be needed. For the latter \(h<p_H\), and the leading displacement for the pair on \(H\) is independent of the varying \(V\) and nonzero throughout, by the two Mackey distances. These calculations are regular in the additional free test digits by Lemma~\ref{calcs:F2.24}.

\proofstep{3}{Regular recovery of the exterior action}\hypertarget{proofstep:6933349}{}  At generic \(\tau\ne0,\tau_H\) the signed exterior table gives the prescription of Lemma~\ref{calcs:F4.3}, with Lemma~\ref{calc:255xh} if \(J\) is least. If a smaller self-twist occurs the table is already correct by Proposition~\ref{calcs:F4.2}. In either situation compute the following expression for a test \(Q=Q_x\) with normalized displacement \(C=[x]\varpi^i\), with any regular transported label specializing to the mark at zero displacement:
\begin{equation}\label{eq:calculation-294}
\fitmath{.86\linewidth}{\mathcal{E}(\tau,x)=
 \frac{J_Y(Q)}{J_Y(T)}
 \frac{\chi_E(f_\beta(\gamma))\,\lambda_{\rm ext}(1-C(b)/y)}
 {\psi_F(4\Tr\gamma-4\Tr\gamma_Q)
                  \,\chi_Q(f_\beta(\gamma_Q))}.}
\end{equation}
Here \(\lambda_{\rm ext}\) is the action recovered from the exterior table alone. Its input has grade \(4i-\delta=i>1\) when nontrivial. By \eqref{eq:calculation-210} and agreement at the mark and throughout distance \(L\) on the two prescribed fields, \eqref{eq:calculation-294} is precisely the discrepancy character evaluated on this input. Indeed the two fields exhaust the ball through \(L\), including the compact changes trivial above \(R/2\).

We verify regularity of \eqref{eq:calculation-294}
at trace zero. We shall also use the following two checks with
the original inducing presentation kept fixed but with a
varying residual trace. In both checks put
\(w=S_F(T,T\kappa_H)-m\), \(q=u-w=2t\), and
\(p_H=m-\min(i,J)\), with \(J\) the break of \(H\).
For a moving marking field use its own least break in the
contact bounds, or compute \(p_H\) directly from the fixed
\(R_\lambda\). Write \(L_0\le R\) for the distance bound
on the tested endpoint, here \(L_0=L\). The checks require
\(w\le L_0<R\), with \(u-2L_0\) growing under dilation.

For \(Q\) at distance at most \(L_0\), the restriction
formula gives
\[
 S_H(U,U_Q)-r
 =S_F(T,Q)+S_F(T\kappa_H,Q)-2m-w
 \le 2L_0-w=q-(u-2L_0).
\]
Use second monics normalized against one another from grade
\(t\). Indeed \(2t\ge(r+1)/2\) and the displacement bound
\(r-q+u-2L_0\), truncated at \((r+1)/2\), added to \(2t\)
exceeds \(r\). Apply \eqref{eq:calculation-196}, using the
ordinary adjustment in the common group. The two middle
sums in \eqref{eq:calculation-90} are identical. The normalized
laws agree there and the change of the matrix term has
weight greater than \(r\) before multiplication by the
coefficient. The column arguments in the ratio have common
orders and leading digits, even when that common digit varies.
The determinant correction from the trace character uses only
the known quotient of test determinants.

For the generation of principal units above the first grade
we use pairs of probes at \(d\) with the same leading displacement. Their residual distance to \(V\) is \(2d-w=q+3\),
odd. In the ground reference square we can also cancel the
middle sums. Prescribe the first label normalized against the
mark above \(d/2\), and the second against the first from
\(d/2\). The latter displacement has order at least \(v+1\),
so \(d+v+1>m\) and \(d\ge(m+1)/2\).
To keep both given polynomials, use the polar calculation of
\eqref{eq:calculation-196}. The quotient of the desired and
current laws is additive and trivial from the ordinary grade,
hence multiplicative on the chosen units. Extend the correction
by Lemma~\ref{calcs:F1.21}, taking identical labels when
the displacements coincide. The same prescription above
\(R/2\) works for the endpoint \(C\), since with
\(a=(m+1)/2\) we have \(2(\lfloor R/2\rfloor+1)\ge a\)
and \(2(\lfloor R/2\rfloor+1)+\min(a,m-L_0)>m\).
In \eqref{eq:calculation-211} the testing fraction is principal.
The matched leading digits cancel in the other evaluations.
This uses the regular ratios of Step~1 of
Lemma~\ref{calcs:F2.24} at fixed contacts, with only the one
free tame digit at the moving mark as in Lemma~\ref{calcs:F4.1}.
In this trace family use the Laurent coordinate
\(\tau-\tau_H\), which is a unit at \(\tau=0\).

For the coefficient readings in \eqref{eq:calculation-289}
keep the polynomial of a probe fixed and multiply its label
by any character \(\eta\) through \(d/2\). At height exactly
\(d/2\) the two reference sums can differ. Write \(F(x)\)
for the summand in \eqref{eq:calculation-90} with the probe
second, \(F(0)=1\), and put
\[
 B_F(x,y)=F(x+y)/(F(x)F(y)).
\]
The added factor is the additive character of the middle
residue grade given by \(\eta\). By nondegeneracy it is
\(B_F(x,y)\) for a unique \(y\). Translation gives the
ratio \(F(y)^{-1}\) of the two sums, hence
\(F(y)^{-2}=B_F(y,y)\) for their squares. This is regular
jointly in the extra digit and the parameter. Indeed the
leading pairing in \eqref{eq:calculation-90} uses the fixed
leading displacement and the leading uniformizer norm,
so its inverse uses only a fixed nonzero residue coefficient.
For a shallower change \(y=0\). The residual distance is
still \(q+3\), and the other evaluations have the same
leading digits in the two comparisons. Dividing by the
respective reference squares therefore allows the full
middle digit in the measurement. This calculation applies
at each working scale.

First recover the recursive digits by the exterior test \eqref{eq:calculation-289} after two successive totally ramified tame cubics, \(n=9\), adjoining compatible roots of the uniformizer. We apply Proposition~\ref{calc:255vl} at each step, also for a nonnormal cubic. This choice works over every residue extension. The lifted quadratic families are the embedded coefficients and normed principal actions with the fixed valuation corrections there, so are still regular. In particular the presentations over \(H\) can be lifted directly by restriction, without choosing any inducing field for a moving quadratic. The nonzero digit in the trace chart and the possible excluded digit are rescaled by fixed units. We use two displacements at the scaled \(d\) of that lemma. The generic digit formula at jump zero was proved for the true polynomial in \eqref{eq:calculation-290}; in the already solved case use Lemma~\ref{calc:255aw} directly. These are fresh readings, with \(v_n=(n\delta-3)/2\)
and \(d_n=(nu+3)/2\). For \(n=9\) the two precisions are
\[
 2v_n+d_n/2=9(\delta+a_0),\qquad
 v_n+d_n/2=9((\delta-1)/2+a_0)+6 .
\]
They cover every embedded ground digit required by
Lemma~\ref{calc:255vc}. The next differences downstairs
have relative orders at least \(a_0+1,a_0+1/2\), both
strictly above \(u/4\). Here the projection to the ground is literal.
For \(\varpi_K^9=\varpi\) put \(c_K=\varpi_K^{-4}\).
Then \(z_K=c_Kz,\ y_K=y\) and
\(A_K(c_KX)=A(X),\ B_K(c_KX)=B(X)\) for the embedded
presentation of Proposition~\ref{calc:255tb}, with the
restriction supplied at each cubic by
Proposition~\ref{calc:255vl}. A digit
\(\varpi^j z^\epsilon\), \(\epsilon=0,1\), becomes
\(\varpi_K^{9j+4\epsilon}z_K^\epsilon\), of order
\(9(2j+\epsilon)\). The residue fields agree. Thus
taking the digits in these positions after the affine
inversion of Lemma~\ref{calcs:F4.3} gives regular ground
coefficients even at \(\tau=0\), by the preceding
calculation of the probe ratios.

In fact the leading affine digit of \(A_\tau\) at odd
weight \(\delta\) changes by the very same \(\ell_\tau\).
To see this, twist the mark by every tame ground \(\alpha\)
and compare with \(\tau_*\). On the compact side
\eqref{calc:262a} reads the residue norm of
\(-\varpi^{-2m}A_\tau(z)\). The norm of \(z\) is fixed, so
the quotient of these residue norms is the square of the
ratio of the leading affine digits. On \(H\) use
\eqref{eq:calculation-89} with \(V_\tau\) first and
\(U_\tau\) second. Their monic difference has fixed leading
linear term at weight \(i\). Thus the norm of its evaluation
at the second coefficient changes by \(\ell_\tau\), by step~(2),
and the further norm to \(F\) squares this ratio.
The marked identities apply since the tame changes of the mark
are induced from its prescribing field. This proves the digit
identity at every generic parameter, and gives an invertible
representative at zero without inverting \(\tau\).
Fill unmeasured digits by zero. At all generic parameters we may therefore use this very polynomial for both prescriptions by Proposition~\ref{calcs:F5.1}.

We now use the two centres in the generation argument of Lemma~\ref{calcs:F4.3} at the original working scale. In the special field use
\[
 \frac{C(b)}y=\frac{C(b)(y-B(b))}{A(b)} .
\]
For \(x\ne0\), the three factors \(C(b),y-B(b),A(b)\)
have actual grades \(4i,\delta,2\delta\). In the auxiliary
filtration only the middle grade changes, to \(\delta-2\),
since \(B(b)\) has grade at least \(\delta+1\). The leading
affine monomial of \(A(b)\) is invertible in the graded
algebra by the fixed residue of \(b^2/\varpi\). Thus the
quotient has actual grade \(i\) and auxiliary weight \(i-2\).
For \(x=0\) the increment vanishes. Take \(i\ge5\) after
scaling. The successive subtractions for \(1-C(b)/y\) are regular at zero, since the leading term of \(A\) just proved invertible permits division by \(y\), and the input starts above the first grade. Only corrections with \(l\ge2\) in that generation are required. The displaced centres used in a correction can have leading digits fixed independently of the family. All these arithmetic and compact factors have the regularity already checked. In particular no division by the trace of \(T\), by the different of a moving inducing field, or by a signed value at a singular test is involved. This proves the claimed regularity of \eqref{eq:calculation-294}.

\proofstep{4}{Regularity of the last-digit character}\hypertarget{proofstep:6937843}{}  At each generic parameter the expression \eqref{eq:calculation-294} is a binary additive character of \(x\) by Lemma~\ref{calcs:F4.4}, since its argument starts in the last possible grade. In the solved case it is trivial. Write it as
\((-1)^{\Tr_{k/\mathbf F_2}(b(\tau)x)} .\)
We extract \(b\) in each sufficiently large residue field
separately. Set \(T'=\tau-\tau_H\). Write the exponent of
\(\mathcal E\) in step~(3) as \(E(\tau,x)\) modulo \(2^M\)
for a fixed denominator \(2^M\), \(M\ge1\). With \(Q_0=|k|\) and brackets denoting
Teichm\"uller lifts, take the coefficient
\[
 \frac{1}{Q_0-1}\sum_{x\in k^\times}[x]^{-1} E(\tau,x)
       \quad\text{in } W(k)/2^M .
\]
At generic \(\tau\) it is \(2^{M-1}[b(\tau)]\), by expanding
the binary trace and summing the powers of \([x]\).
Compute it instead from the trace expression of step~(3).
Only powers of \(x\) in the doubling orbit of one contribute.
By step~(1) of Lemma~\ref{calcs:F1.21}, on the fixed finite
support the contributing exponents are \(2^j\) with
\(|j|\) bounded independently of \(k\). Thus the digit at
\(2^{M-1}\) in the Teichm\"uller expansion is a polynomial
in \(T'\) and its inverse, allowing bounded inverse Frobenius
powers, with bounds independent of \(k\). This gives a representative
for \(b\) regular at \(\tau=0\), since \(\tau_H\ne0\).
The calculation requires no assertion about the compact
inverse of a new mark at zero.

We must check the kernel using the actual inductions
from \(P\). Their normalized displacement \(C_P\) need
only agree with the chosen \(C=[x]\varpi^i\) at order
\(2i\). Indeed \(B_0=4i-\delta=i\), and
\[
 \frac{1-C_P(b)/y}{1-C(b)/y}
 =1-\frac{(C_P-C)(b)}{y-C(b)}
 \ \in\ U_D^{\,2(2i+1)-\delta}=U_D^{i+2}.
\]
Both alternatives of Lemma~\ref{calcs:F4.4} kill this
subgroup. In the nontrivial alternative the principal
ratio is that of \(\Pi\kappa_P\) and \(\Pi\) in the same
presentation. Their compact values coincide on the mark
and on every test induced from \(P\), since twisting
such tests by \(\kappa_P\) fixes them. In their quotient
of \eqref{eq:calculation-210} the factors from the test
label cancel, leaving the principal ratio on
\(1-C_P(b)/y\) or its inverse. Hence in either alternative
\(\mathcal E(\tau,x)=1\) for \(x=c(z_0^2+c'\tau z_0)\)
by \eqref{eq:calculation-293}.

Residue trace duality now gives
\((cb)^{1/2}+c'\tau\,cb=0 .\)
Square the identity to obtain
\[
 cb\bigl(1+(c'\tau)^2cb\bigr)=0.
\]
After clearing the bounded inverse Frobenius powers and the
denominators away from \(\tau_H\), the degree is bounded
independently of the residue extension. In each sufficiently
large field the identity holds away from \(0,\tau_H\), hence
identically. The ring of perfected rational functions is a domain,
so either \(b=0\) or \(cb=(c'\tau)^{-2}\). The second has a pole at zero. Consequently \(b=0\). Since the leading digits of \(C(b)/y\) at grade \(i\) exhaust the residue field, Lemma~\ref{calcs:F4.4} rules out the nonidentity principal alternative. The assertion descends from the large residue extensions by the exterior ratios and generation in Lemma~\ref{calcs:F4.3}. This proves the principal assertion. It leaves the valuation action and the comparisons beyond the two inducing fields inside the minimum to be determined.
\end{proof}

\begin{lemma}[Odd tame compatibility at an induced mark]\label{calcs:F4.6}\label{calc:255xj}
In the upper nonsplit range \(m\le u<2m\) with \(m\ge5\),
the two fixed-pair constructions at an induced minimizing mark commute with every tame extension of odd degree. On the arithmetic side use actual restriction; on the compact side use the embedded coefficient with unsigned norm action. This is compatibility of the explicitly marked constructions.
\end{lemma}
\begin{proof}
Factor such an extension into an odd unramified extension and a totally ramified tame extension over it. For the latter choose a uniformizer whose odd power is a ground uniformizer, by the tame unit adjustment, and factor the radical by its prime factors. It suffices to check cyclic extensions of odd prime degree and nonnormal totally ramified radicals of odd prime degree.

Write \(K/F\) for a prime step and \(n=[K:F]\). The tame permutation determinant is unramified (inertia permutes by odd cycles); write \(\epsilon\) for its value at a uniformizer. At the trace additive character the power rule of Proposition~\ref{calcs:F2.8} is
\begin{equation*}
\fitmath{.987\linewidth}{J_{Y_K}(Q_K)=\epsilon J_Y(Q)^n,\qquad
       J_{\Pi_K}(Q_K)=\epsilon J_\Pi(Q)^n}
\end{equation*}
at a minimizing test. Off the minimum the corresponding signs are both one for scalars and quadratics with wild-irreducible core. On the arithmetic side this follows by the same tame permutation formula: there are no wild invariants, the rank is even, the induction constant squared is the determinant on \(-1\), and the Swan is odd just at the minimum. A true odd quadratic also has the factor \(\epsilon\) in its own standard. On the compact side the calculations in Proposition~\ref{calc:255tb}, Proposition~\ref{calcs:F2.8}, Proposition~\ref{calc:255vw} depend only on these parities, odd ramification index and the quadratic lift. In particular Step~2 of Proposition~\ref{calc:255tb} compares
the two normalizations by ordered products over the embeddings
also for the nonnormal radical. The nonminimal quadratic
action is principal or squared. An unramified-inducing test can be treated by scalar induction after the unramified quadratic, using Proposition~\ref{calc:255wc}.

For every step the rank-two input is already given by
Proposition~\ref{prop:tamelabel}: the coefficient is embedded,
and the normed label acquires \(\epsilon\) at a field uniformizer.
This applies also to the test after making a scalar translation.

Suppose first that \(K/F\) is cyclic. The fixed-pair answer
\(\rho\) for the lifted compact type is invariant by uniqueness.
Choose \(t\in W_F\) lifting a generator of \(W_F/W_K\) and \(A\)
with \(A\rho(w)A^{-1}=\rho(twt^{-1})\) for \(w\in W_K\).
Since \(t^n\in W_K\), the operator \(\rho(t^n)^{-1}A^n\)
commutes with \(\rho(W_K)\) and is scalar by irreducibility.
Rescale \(A\) so that
\[
 A^n=\rho(t^n).
\]
This is the power relation required to extend \(\rho\) by
\(t\mapsto A\). Two extensions differ by a character of
\(W_F/W_K\). The quotient of the prescribed determinant by
the determinant of any extension is also such a character.
Fourth powering is bijective on this odd character group,
so exactly one extension \(Y_0\) has the prescribed determinant.

Use the two references \(T=\Ind_{P/F}\chi\) and
\(T'=\Ind_{P'/F}\chi'\) of \eqref{calc:306a}. They have
distance \(L\) and are both minimizing for the same compact
presentation by Proposition~\ref{calcs:F1.27}. The residue
degree of \(K/F\) is odd, so \(PK,P'K\) remain companions.
Their inducing characters are \(\chi\circ N_{PK/P}\) and
\(\chi'\circ N_{P'K/P'}\) by restriction. The two tests
have distance \(e(K/F)L\) there, with the genuine quadratic
labels described above. The following argument applies to each triple. With the
notation \((P,\chi,T)\) for the triple in question, put
\[
 Z_0=Y_0|_{W_P}\otimes\chi^{-1},\qquad
 Z=Y|_{W_P}\otimes\chi^{-1}.
\]
The restriction of \(Z_0\) to \(PK\) is the odd quartic at
the lifted pair. Thus \(Z_0\) is irreducible, of Swan \(2L+u\)
by tame scaling. This is also the Swan of \(Z\), by
\eqref{calc:253c}, and their determinants agree.
To see the precise range of twists in Step~2 of
Proposition~\ref{calcs:F2.8}, take a character \(\alpha\) of
\(P^\times\) of Swan \(h<(2L+u)/4\). This bound is below
\(m-i=\Sw_P\chi\) since \(u<2m\) and \(L=m-2i\).
Hence \(Q=\Ind_{P/F}(\chi\alpha)\) still has odd Swan \(m>2i\).
A reducible induction would have two scalar constituents
differing by \(\kappa_P\), hence of equal Swan if the sum
exceeds \(2i\). Thus \(Q\) is irreducible. By Mackey and
\(\Sw_P(\chi/\chi^\sigma)=L\),
\[
 S(T,Q)\le 2i+h+\max(h,L)
          =m+\max(h,2h-L)<m+u/2 .
\]
This puts \(Q\) in the minimizing ball by \eqref{eq:ball}.
For these twists \(Y_0|_{W_K}=\rho\) is the fixed-pair
answer upstairs and \(Y\) is the answer downstairs. Thus
\[
 \epsilon J_{Y_0}(Q)^n
   =J_{\rho}(Q_K)=J_{\Pi_K}(Q_K)
   =\epsilon J_\Pi(Q)^n=\epsilon J_Y(Q)^n .
\]
Here the arithmetic tensor for \(Y_0\) has the same Swan
as for \(Y\), by scaling from the common minimum upstairs.
The projection formula identifies the two ground tensors
with the inductions of \(Z_0\alpha^{-1},Z\alpha^{-1}\).
Cancelling their common induction constant gives equality
of the \(n\)-th powers of these two standard factors.

The same comparison is valid with all low twists over cofinal
auxiliary fields. Choose the primes of Lemma~\ref{calcs:F2.1}
simultaneously for \(F,K\), avoiding \(n\). An unramified
degree \(n\) leaves the large prime order of the residue size
modulo the auxiliary ramification prime unchanged. For a ramified
step choose \(\varpi_K^n=\varpi_F\). If the auxiliary
radical satisfies \(v^r=\varpi_F\), take \(an+br=1\).
Then \((v^a\varpi_K^b)^r=\varpi_K\), so the compositum
has the required radical presentation also over \(K\). The direct norm prescriptions on the
compositum agree by transitivity. Lemma~\ref{calcs:F1.30}
identifies the fixed-pair lifts there, so the descent over the
auxiliary base is the restriction of \(Y_0\) by uniqueness with
determinant. Thus we compare all low twists over each enlarged
field, including twists which do not come from below.
Since \(L=m-2i\ge m/3\) is odd, \(L\ge3\). Thus
\(2L+u\ge4L+1\ge13\), and the odd-power assertion of
Lemma~\ref{calc:255xq} applies over both inducing fields.
Here we use only Steps~1 and~2 of that lemma on the ordinary
inputs, independently of its assertion about specialization.
This gives \(Y_0|_{W_P}\simeq Y|_{W_P}\) and the same
over \(P'\). The intertwining line over \(P\) leaves only
\(Y,Y\kappa_P\). Over \(P'\) the character \(\kappa_P\)
is unramified quadratic. It cannot fix the restriction of
\(Y\), since any intertwiner would be scalar on wild
inertia by \eqref{calc:253c}. Thus \(Y_0\simeq Y\).

For a nonnormal prime radical let \(F_f/F\) be unramified of
degree \(f=\operatorname{ord}_n(|k_F|)\), so that \(KF_f/F_f\)
is cyclic. On the \(n\) conjugates inertia acts by translations
and Frobenius by an affine map of multiplier \(|k_F|\).
Translations have odd order, hence \(\epsilon^f=1\). Thus the
quadratic valuation sign also agrees in the two orders of lifting.
Use the cyclic assertion for the odd part of \(f\) and iterate
Propositions~\ref{calc:255wc} and~\ref{calc:255vv} for its
two-part. For \(m<4e_F\) use those same proofs with the
precision checks of Step~2 of Proposition~\ref{calcs:F5.12},
only for the earlier fixed-pair and compact lifting results.
In particular \(R/2>1\) since \(R>L\ge3\), and the
companion argument uses the ball through \(L<R\) and
the strict inequality \((2L+u)/4>L\ge i\). At each unramified quadratic step the two preceding fields
coincide after extension. Retain the first lifted mark and
take as companion the field cut out by the product of
the quadratic character of the first field with the new
unramified quadratic character. Use \eqref{calc:306a} to
choose the second test over this companion. The cyclic
step of degree \(n\) preserves this pair. Thus on \(KF_f\)
the two paths use the same first mark and pair of fields.
Both compact constructions have
the same embedded coefficient and normed quartic label, hence
the same arithmetic answer. The two answers over \(K\) therefore
differ by an unramified twist, by irreducibility on wild inertia.
Its order divides four by the determinant. At the lifted
mark the two signed values are both \(\epsilon J_Y(T)^n\),
one by arithmetic restriction and one by the compact power
rule and the marked identity. The tensor has rank eight
and Swan \(n(2m+u)\), so the unramified twist exponent is
odd, independently of the additive conductor. This kills
the last ambiguity. This proves
compatibility also over the auxiliary field of \eqref{calc:243a}.

\end{proof}

\subsection{A common sign and variation of minimizing tests}

\begin{proposition}[A common sign for all exterior factors]\label{calcs:F4.7}\label{calc:255xk}
Let \(m>4e_F,\ m\le u<2m,\ 2L<u\). At every marking of a fixed arithmetic input \(Y\) the compact inverses are now the same up to unramified quadratic twist. In particular their full signed exterior tables agree. There is one sign
\(\sigma(Y)=w_F(Y)/w_F(\Pi)\in\{1,-1\}\)
such that at every line or irreducible quadratic test \(Q\) outside the minimizing locus
\begin{equation}\label{eq:calculation-295}
\fitmath{.86\linewidth}{\frac{w_F(Y Q^\vee)}{w_F(\Pi\times Q^\vee)}
                 =\sigma(Y)^{\,\Sw_F(Y Q^\vee)/2}.}
\end{equation}
Here \(w_F(\Pi)\) means the compact standard. The remaining individual discrepancies on the minimizing locus are signs, constant on all minimizing inductions from each pair of prescribing fields. For this last constancy take the signed quotient for one fixed inverse, throughout the locus. A scalar saturation is handled by moving the scalar as in Proposition~\ref{calc:255vy}.
\end{proposition}
\begin{proof}
We prove the assertion. We can assume \eqref{eq:calculation-285}, work over the auxiliary field of \eqref{calc:243a} by Lemma~\ref{calc:255xj}, and split a primitive mark by Proposition~\ref{calc:255vt}. We use \(J\) for the least geometric self-twist break. Work at the scales of Lemma~\ref{calc:255xg}, with
margins increased as necessary. Take residue size greater
than two in both coprime towers of Lemma~\ref{calcs:F2.1}
before any unramified quadratic step. This supplies the two
distinct nonzero centres over the base of that step. The inequalities used here
persist on changing the minimizing mark. Indeed if the least
inducing breaks differ, the smaller exceeds \(\delta/2\)
by the contact calculation in Step~1 of
Proposition~\ref{calcs:F2.32}. Thus both satisfy
\(2(m-2i)<u\), and \eqref{eq:calculation-285} at one
forces \(J=\delta/3\) and the same equality at the other.
For equal breaks this is immediate. Moreover an exterior
contact \(h>R\) is unchanged on moving the centre anywhere
in the minimizing ball, by strict comparison. These are
assertions for one fixed arithmetic input.

\proofstep{1}{Transporting the exterior action selection}\hypertarget{proofstep:6947678}{} We transfer the selection of Lemma~\ref{calc:255xi}.  Begin with an induced mark with \(L>R/2\). We need only show that the exterior action and the field action have identical values on \(1-C(b)/y\) for normalized displacements of order \(2i\) in quadratic grades. These test every digit at \(B_0=4i-\delta\), which is the last possible grade of a nontrivial principal discrepancy by Lemma~\ref{calc:255xh}. Equivalently \eqref{eq:calculation-294} must be one there, by the two-field count at \(L\). The regularity argument in Lemma~\ref{calcs:F4.5} applies to these tests whenever the distances used to recover the exterior law are constant, the leading units invertible and the compact arithmetic data regular. It uses only the two exterior readings after two cubics, the generation by exterior ratios, and the arithmetic ratio at the specified displacement. We detail why these hypotheses persist.

If \(i>J\), then \(\delta=3J\) and \(m>3J\). We use precisely the trace deformation in Lemma~\ref{calcs:F4.5}, now with \(J\) as the varied weight, the given test at trace digit zero, and the original residual monic difference fixed. Here \(w=J,\ p_H=m-J,\ r-q=J\). Only the trace digit of \(R_1\), which is nonzero, has to be omitted. For all other nonzero digits the new least break is \(J\). If the geometric self-twist break has decreased, use
Proposition~\ref{calcs:F4.2}. Otherwise already
Lemma~\ref{calcs:F4.4} suffices. The new distance bound is
\(m-2J>L\), and the last possible discrepancy grade is
\(4J-\delta=J\). For the fixed displacements
\(C=[x]\varpi^i\), \(x\ne0\), one has
\[
 v_D(C(b)/y)=4i-\delta=J+4(i-J)>J .
\]
Thus both principal alternatives give one in
\eqref{eq:calculation-294} for these tests at every
generic parameter. At zero the same argument is required
at the last grade itself. The two exterior probes remain
available by \(L>R/2\). For the endpoint estimate in
Step~3 of Lemma~\ref{calcs:F4.5} use \(L_0=L\) and
\(w=J<L\), with \(u-2L=4i-\delta>0\). The leading unit
is a fixed multiple of \(\tau-\tau_H\) as in that lemma.
We specialize the character as described below.

If \(J>i\), then \(\delta=3i,\ w=2J-i,\ p_H=m-i,\ r-q=i\)
by step~(3) of Proposition~\ref{calcs:F4.2}.
In particular \(i<2J-i<L\), so \(m>3i\). The first residual quadratic has trace weight \(i\), the second larger. Multiply the leading trace difference by a nonzero residue variable with special value 1, keeping the remaining data normalized as in Lemma~\ref{calc:255wz}. Away from 1 the second quadratic has least break \(i< J\), and its field descends below \(J\). The two residual fields are different: the common-field alternative would have distance at most \(r-2i\) or odd distance, whereas \(q=r-i\) is even. Here \(r-q=i<J\le r/3\). Apply step~(1) of
Lemma~\ref{calcs:F4.3} to the two fields of break \(i\).
The odd pair Swan \(2r-i>4r/3\) gives pure slope
\((2r-i)/4>J\), hence an actual nonsplit input after
induction. The descended field gives a self-twist of break \(i\). Either Proposition~\ref{calcs:F4.2} applies or the minimum is now \(i\), with distance \(w'=i\) since the smaller distance alternative of Proposition~\ref{calcs:F4.2} requires \(4i-\delta<i\). We apply Lemma~\ref{calcs:F4.5}. The exterior measurements use fixed distances below \(p_H\), and the minimizing ratio has the regular angular calculation on the punctured line of Proposition~\ref{calcs:F4.2}. Here \(U\) is fixed. Write \(\tau\) for the nonzero
parameter multiplying the leading linear displacement.
In the tame variation at the mark the ratio of the norms
of its evaluations at the coefficient of \(U\), relative
to any generic \(\tau_*\), has residue
\((\tau/\tau_*)^2\) over \(H\). The further norm to \(F\)
squares this again. In \eqref{calc:262a} the norm ratio
is the square of the ratio of the leading affine digits
of \(A\), since the quadratic uniformizer is fixed.
Tame duality gives that digit ratio as
\((\tau/\tau_*)^2\), a unit also at 1. The same calculation
at 1 uses just the marked tame comparisons. Thus the
two-probe recovery, division by \(y\) and the ratios in
Step~3 of Lemma~\ref{calcs:F4.5} work on \(\tau\ne0\)
with \(L_0=L\), since \(w=2J-i<L\). They involve no
choice of a varying descended inducing field.

Here is the specialization in both cases. Keep \(x\)
free in \(C=[x]\varpi^i\). At the special parameter
\eqref{eq:calculation-294} is a binary additive character
of \(x\) by Lemma~\ref{calcs:F4.4}, since this argument
tests the last grade. At generic parameters it is identically
one. Its constant at \(x=0\) is one throughout. Fix \(x\) in each sufficiently large residue field.
The calculation of step~(3) of Lemma~\ref{calcs:F4.5}
expresses the quotient as a trace phase with bounded Laurent
support in \(\tau-\tau_H\) in the first case and in \(\tau\)
in the second. The special point corresponds to a nonzero
value of this coordinate in both cases. The support bound
is independent of \(x\), since the successive corrections
use the same two centres and invert only their fixed leading
units and the units just computed. The phase is one on the
residue torus with only this point omitted. Part~(2) of
Lemma~\ref{lem:bounded-diff} gives its value one there too.
This applies to all \(x\), so the last grade has trivial
action. The case \(J=i,\ m>3i\) is
Lemma~\ref{calcs:F4.5} itself.

If \(J=i,\ m=3i\), pass if necessary to the unramified quadratic for the projective triple of Proposition~\ref{calc:255wd}. We use the common inverse at two of its distinct projective fields. The action recovered from the exterior measurements is the same, using the same marked test and coefficient. If its principal discrepancy were nontrivial, Lemma~\ref{calcs:F4.4} at the two fields would identify it simultaneously with the label changes by both twists. This comparison persists in arbitrarily large odd
scalings. Indeed a nontrivial discrepancy at its last
grade \(B_0>1\) stays nontrivial at \(nB_0\) by the
surjective residue trace in Step~1 of
Lemma~\ref{calcs:F4.4}. Hence the two changes would agree
on \(U_D^2\) at every such scale. The product of the two
twisting characters is the third projective character. The three twisted classes can all be presented at the same coefficient by the two-probe argument at the end of Lemma~\ref{calcs:F4.4}, and their principal actions can be compared there by Proposition~\ref{calc:255ta}, Proposition~\ref{calc:255vv}. More directly equality of the first two changes on \(U_D^2\) in arbitrarily large further scalings implies the two twisted classes are unramified translates: any nonzero last principal grade of their ratio scales strictly above one. Twisting back, Proposition~\ref{calcs:F2.22} would give an unramified self-equivalence of \(Y\) twisted by the third projective character, impossible by \eqref{calc:253c} for that field. The principal conclusion holds before the unramified quadratic as well. Indeed the generating ratios over it agree with the squares of the ground ratios by Proposition~\ref{calc:255wc}, Proposition~\ref{calc:255vw}, and the exterior character over it is invariant. This power alone would lose a sign. We use the trace argument in the proof of
Lemma~\ref{calc:255wa}. Its statement alone concerns
minimizing quotients, so we check the exterior ratios as well. The inverse and the recovered exterior action agree on the tested principal arguments over the quadratic. Over residue extensions of degree \(2n\) for arbitrarily large odd primes \(n\), the exterior action on those arguments is computed by exactly the same exterior factorizations with free residue digits as in Lemma~\ref{calcs:F4.3}. Their normalized comparisons are polynomial trace phases relative to displacement zero. The fixed arithmetic inputs, normalized polynomial, and labels there are the genuine unramified lifts by Proposition~\ref{calcs:F2.26}, Proposition~\ref{calcs:F2.19}, and the signed exterior ratios lift in the same sense, with testing valuation signs cancelling. In the present case the field \(H\) is already defined, so Lemma~\ref{calcs:F2.24} on \(H\) applies directly to all these fixed-contact ratios, without an extra auxiliary degree. The same zero-constant trace argument as in Lemma~\ref{calcs:F2.24} therefore gives equality on the ground at these displacements. Indeed it suffices to test \(C=[x]\varpi^i\) with the
free residue digit \(x\). The true order of \(C(b)/y\) is at
least \(i\), and its auxiliary weight is at least \(i-2>1\)
at these scales. The two distinct nonzero centres for the
corrections of weight at least two can be fixed over the
working field and kept in every residue extension. At \(x=0\)
all corrections vanish and each generating ratio is one.
In detail, use the second check of Step~3 of
Lemma~\ref{calcs:F4.5} for each elementary ratio.
Here \(w=L=i\) and \(d<p_H\), so the residual angular
grade is absent and the two reference angular factors cancel.
At fixed precision the successive corrections are polynomials
in the residue coordinates of \(x\), allowing inverse
Frobenius. Only fixed leading units are inverted. The
fixed principal actions are normed and evaluated with the
trace characters as in Step~4 of Lemma~\ref{calcs:F2.24}.
Hence the comparison with the true action is the same
bounded trace expression over the ground and over the
extensions, with zero constant at \(x=0\). Part~(3) of
Lemma~\ref{lem:bounded-diff} now gives the ground identity.
This proves the selection for a projective marking. For a primitive mark use its cubic.

\proofstep{2}{Residual sign at the selected mark}\hypertarget{proofstep:6953871}{}  In Lemma~\ref{calcs:F4.3} the remaining action on \(b\) is a sign since \(b^2\) is a ground element times a principal unit of grade at least two by the quadratic equation. Call the sign \(\sigma\). The arguments in Lemma~\ref{calcs:F4.3} have even valuation equal to minus the relevant Swan, with residues and ground powers immaterial, by \eqref{calc:257b}, \eqref{eq:calculation-211}. In particular the standard has valuation \(-2m\), so its ratio is \(\sigma\). This gives \eqref{eq:calculation-295} for all the tested contacts. A contact lost in the two-grade change of the minimum is included after further odd scaling: every strict original gap from \(R\) grows, and the standard ratio is carried to its odd power. Thus the formula on the ground follows by Proposition~\ref{calc:255tb}, Lemma~\ref{calc:255ve} and coprime towers. For an auxiliary odd degree as in Lemma~\ref{calcs:F4.6}
apply step~(4) of Proposition~\ref{calcs:F4.2}. Every tame
change remains exterior, so \eqref{eq:calculation-295} gives
the required signs upstairs. Both the discrepancy and the
standard sign descend unchanged. The exponent in
\eqref{eq:calculation-295} is multiplied by the odd
ramification index, which preserves its parity. Unramified quadratic inductions use the scalar assertion over the unramified quadratic and Proposition~\ref{calcs:F2.26}; the standard sign squares to one there. Their ground Swan is twice the scalar Swan over that extension, and the latter is even. These arguments concern only the exterior comparisons and do not descend a minimizing sign by squaring.

\proofstep{3}{Comparing arbitrary marks with selected marks}\hypertarget{proofstep:6955649}{}  Compare any induced inverse with a selected one, at first over the same enlarged ground field. If \(L\le R/2\) for the given mark, Proposition~\ref{calc:255wh} supplies a selected mark after scaling with break just above \(\delta/2\), since then \(\delta<R\). Otherwise take either selected mark. By Proposition~\ref{calcs:F2.32}, Lemma~\ref{calc:255wi} the two inverses at the fixed \(Y\) have a common normalized presentation and a quadratic field-label quotient with last principal grade \(T<R\). Its values at ratios of the exterior probes from the given inducing field are one when the probes have the same contact: the given inverse has the correct individual factors there and the selected inverse has \eqref{eq:calculation-295}. Thus the last-grade argument of Lemma~\ref{calcs:F4.4} applies to the quotient on these ratios. If both marks are selected, the ratios in fact agree at every pair of tests of equal given exterior contact. To see that equal contacts suffice even at auxiliary
grade one, take \(Z=y/C_0\) of Lemma~\ref{calcs:F4.3}.
After removing a ground factor the quotient at two
centres \(a'C_0,a''C_0\) is
\[
 \frac{1-Z/a'}{1-Z/a''}
   \equiv 1+\bigl(1/a''-1/a'\bigr)Z
        \pmod{\mathcal L^2}.
\]
Every residue is a difference of two nonzero residues
since the residue field has more than two elements.
At higher grades each \(E_i\) in that lemma is itself
an equal-contact ratio. This kills the quotient on
\(U_D^2\), hence on all principal units by further scaling.

If \(L\le R/2\), then \(B_0\ge R\), so only the strict
argument \(T_0<B_0\) is needed. In the scaled letters
\(h=R+5/2,\ t=T_0-5a,\ 0\le a\le3\), it uses
\[
 2s-h=h-t\ge R-T_0+5/2,\qquad
 2(s-L)=B_0-t+5\ge B_0-T_0+5 .
\]
Both margins grow since the old last grade is strictly
below the old \(R\). Here the whole principal quotient
lifts by norm, so this also tests an old last grade one.
Only the ratios at the given inducing field are used
in this strict argument. The norm-lift comparison Proposition~\ref{calcs:F2.19} applies to the common presentations. In both instances the quotient is now at most an unramified quadratic by Proposition~\ref{calcs:F2.32}. This descends through the auxiliary fields: a positive last grade of the original quotient would persist by norm and trace on the lifted field. For primitive markings take a common odd tame extension splitting the marks into induced ones. In the compositum of their projective splitting fields the fixed field of a Sylow two-subgroup suffices, since its image in each permutation group on three lines fixes one of them. This field contains a suitable cubic for each primitive mark.
For each mark first lift to its own cubic by
Propositions~\ref{calcs:F2.17} and~\ref{calcs:F2.19}.
In the nonnormal case Proposition~\ref{calcs:F2.26} identifies
the selected lift with the fixed-pair inverse of the actual
restriction. Indeed its proof uses the new companion over the
unramified quadratic and distinguishes the two choices at the
old companion on the cubic. The remaining extension to the
common field has odd degree and the mark is now induced, so
Lemma~\ref{calcs:F4.6} applies. The embedded quartic coefficient
and the norm of its label are the same along both paths for
any one compact input. The power calculation of
\eqref{eq:calculation-238} at the first cubic uses only the
normalized representatives. At the minimum the permutation
determinant contributes \(\epsilon\) at the odd tensor Swan.
The testing label in \eqref{calc:262a} has the same sign at
its argument of order \(-(2m+u)\). At an exterior test the
Swan is even and in \eqref{eq:calculation-211} the additional
testing argument is principal. Thus the signs cancel in
each quotient before any further dilation. The exterior
formula descends as above. For two markings the lifted compact values have
one constant ratio on the minimum, since the two classes
upstairs differ at most by an unramified quadratic twist
and every minimizing Swan is odd. Every tame change remains
in the minimum. Step~(4) of Proposition~\ref{calcs:F4.2}
applied to this compact quotient gives the same constant
sign below. The compact signed local converse after the corresponding unramified quadratic twist now identifies the classes. Thus all exterior signs agree for every choice, since their Swans are even.

Finally every induced minimizing test can itself be marked. Its marked answer is exact by construction, so the discrepancy for any other mark is a sign, constant at all minima from this pair of fields since every minimizing Swan is odd. For a primitive test take its odd cubic. There the
test and every tame change of it are induced, so the preceding
sign assertion applies. Step~(4) of Proposition~\ref{calcs:F4.2}
descends that sign. In particular two exterior probes of equal pair
Swan have equal arithmetic and compact ratios by
\eqref{eq:calculation-295}. This holds separately for
each arithmetic input satisfying the hypotheses and on
each odd tame lift at its induced mark by
Lemma~\ref{calcs:F4.6}. It requires neither a common least
self-twist nor a common standard sign for different inputs.
The standard sign and the possible differences of unramified
quadratic translates remain to be determined.
\end{proof}

\begin{lemma}[Invariance of minimizing discrepancies under label changes]\label{calcs:F4.8}\label{calc:255xl}
Work at the equality in Proposition~\ref{calc:255xk}, with an actual least geometric induction \(H\) and an induced mark. Put \(J=\Sw\kappa_H,\ t=q/2\), in the notation of Lemma~\ref{calc:255xg}. Assume \(L>R/2\), as can be arranged there. Fix the ordinary polynomial of the residual \(V\) over \(H\) normalized at \(U\) as in Lemma~\ref{calcs:F4.3}, with coefficient \(v_0\). Change its field label by any character \(\zeta\) through height \(t\). This includes the middle grade. Put \(Y_\zeta=\Ind_{H/F}(\nu V_\zeta)\) and let \(\Pi_\zeta\) be the inverse at the same marking. Then on the whole minimum
\begin{equation}\label{eq:calculation-296}
\fitmath{.86\linewidth}{\frac{J_{Y_\zeta}(Q)}{J_{\Pi_\zeta}(Q)}
                    =\frac{J_Y(Q)}{J_\Pi(Q)}.}
\end{equation}
\end{lemma}
\begin{proof}
In particular this is invariance of the remaining signs under the full group of choices of extension of the normalized law above \(t\). We first check membership without assuming that a change
of label preserves the least geometric self-twist. Put
\(s_H=(r+q)/4\). The original \(VU^\vee\) is pure of
this slope, of strict denominator four. Both \(V,U\) are
scalar above \(s_H\), and already on a left neighborhood
of \(s_H\) since neither trace-zero adjoint of dimension
three can have this slope. The common ordinary group gives
\(S_H(V,V_\zeta)\le r+t<4s_H\). Indeed if
\(\Hom(V,V_\zeta)\) had no invariants on the upper groups
arbitrarily close to \(s_H\) from below, its Swan integral
would be at least \(4s_H\). Choose such a group in the scalar
interval with a nonzero intertwiner. The common scalar
eigenspace in \(V_\zeta\) is stable under the full Weil
group by normality and the invariance of the scalar of \(V\).
It is therefore all of \(V_\zeta\). Restricting further gives
the same scalar on all deeper groups. Thus \(V_\zeta U^\vee\)
is pure of slope \(s_H\), as in Step~1 of
Lemma~\ref{calcs:F3.10}.

Here \(r=2m+w-4J,\ q=u-w\), so
\[
 s_H=(2m+u)/4-J,\qquad (s_H+J)/2=(2m+u)/8>J .
\]
For \(J\le i\), use \(2m+u>4m-4i\ge8i\).
For \(J>i\), use \(2J-i<L\) to obtain
\(8J<4m-4i<4m-3i=2m+u\).
In particular \(s_H>J\), so induction gives a pure tensor
\(Y_\zeta T^\vee\) of Swan \(2m+u\). Its slope has
denominator eight. Each irreducible constituent has integral
Swan and hence dimension divisible by eight. This proves
irreducibility of the tensor and of \(Y_\zeta\). The depth is still \(m/2\)
since \(h(\nu)=m-J>r/2\), and \eqref{calc:249a} proves
minimality at \(T\).

We use cofinal odd tame scalings with \(u\equiv1\bmod4\), at which all strict initial gaps increase without bound. The chosen label change lifts by norm by the rank-two calculation of Lemma~\ref{calc:255xj} and has height at most the scaled \(t\). We may work on a given embedded \(Q\); in particular \(R-h\) is arbitrarily large for \(h=S(T,Q)-m\). Take a normalized ground coefficient for \(Q\) of displacement \(C\) as in \eqref{eq:calculation-210}, with \(v_E C\ge m-h\) if \(h>R/2\) and zero displacement otherwise. A change trivial above \(R/2\) does not affect the compact field argument. Take \(c_0=r-q\ge13\) by a further such scaling. Keep this
ramification index fixed during the residue specialization.
Choose it over the field where \(H\) and the induced mark are
defined, using Lemma~\ref{calcs:F2.1}. At this scale fix all
precision bounds, then increase the residue degree. We use
two distinct nonzero residue digits for the exterior centres.
All characters of a required quotient \(U^b/U^{h+1}\),
\(1\le b\le h\), extend to characters of \(U^1/U^{h+1}\)
by finite abelian duality. The residue and uniformizer actions
can be specified independently. These choices are made over
the current field in each fiber. Only the prescribed inputs
and their marked inverses need compatible lifts. In particular
the signed rank-two comparisons in Lemma~\ref{calcs:F2.24}
apply to a primitive probe over this very field.

\proofstep{1}{Two extra grades in the dual calculation}\hypertarget{proofstep:6961083}{}  Make the trace perturbation \(V_s\) of Lemma~\ref{calcs:F4.3}, \(s=0\) the original input. Work on the generic fiber with all changes of its label through height \(t+2\). They are ordinary-label changes since \(t+2<r/2\) at these scales. Even when the normalized agreement above
\((q+2)/2\) is lost, the same scalar argument as at zero
applies, now with \(S_H(V_s,V_{s,\zeta'})\le r+t+2<r+q+2\).
The unchanged trace weight \(c_0-2\) gives an inducing field
descending below \(J\) as in Step~1 of
Lemma~\ref{calcs:F4.3}. Since \(3(c_0-2)<\delta-2\),
Proposition~\ref{calcs:F4.2} still applies. The following elementary observation explains the two extra grades.

In a pair of odd quadratics over \(H\) with first coefficient \(v_s\), let two second inputs \(Z_1,Z_2\) have the same positive distance \(S\in\{q,q+2,q+3\}\) to the first. Suppose their mutual distance is below \(q\) by a growing margin. We use second monics \(g_1,g_2\) with normalized agreement to one another from grade \(t-2\), and take the first unperturbed label normalized against them above \(S/2\). In this assertion individual normalization against the first only concerns the unperturbed label, and follows in our applications by composing the agreements in \eqref{eq:calculation-196}. Then the change in the ratio of their pair values under an additional first-label character \(\zeta'\) through \(t+2\) is exactly
\begin{equation}\label{eq:calculation-297}
\fitmath{.86\linewidth}{\zeta'(g_2(v_s)/g_1(v_s))^{-1}}
\end{equation}
for the second value divided by the first.

Use the unsquared unit sum preceding the final ordinary
averaging in \eqref{eq:calculation-90}. Put \(a_H=(r+1)/2\),
\(v=r-S,\ \ell=a_H-v,\ k=t+3,\ b=S+1-k\).
In the first field set
\[
 F_j(x)=\theta_j(x)^{-1}\psi^\circ(-c_j(x-1)),
 \qquad v_{K_s}(c_j)=-S,\quad K_s=H[v_s],
\]
where \(\theta_j\) is the first multiplier character divided
by the \(j\)-th second one, read on \(U_{K_s}^\ell\).
The coefficient and the character are those following
\eqref{eq:calculation-90}. In particular \(F_j(1)=1\).
The unperturbed normalized agreements give \(F_j=1\)
on \(U^k\), since \(k>S/2\). A change \(\zeta'\)
multiplies each summand by \(\zeta'(x)^{-1}\) and the
first column by \(\zeta'(g_j(v_s))^{-1}\). This is the
cell calculation after \eqref{calc:270d}, before choosing
a stationary grade. It only requires that the change be
trivial on \(U^{a_H}\).

Here \(c_0\le r/3\), since \(r=2m-3J\) for \(J\le i\)
and \(r=2m-2J-i>m\) for \(J>i\). Thus \(t\ge c_0\ge13\).
To see which units survive, replace \(x\) by \(x(1+z)\)
with \(z\in\pp_{K_s}^k\). Since \(F_j(1+z)=1\) and
\(\zeta'\) is trivial on \(U^k\), the summand changes by
\(\psi^\circ(-c_j(x-1)z)\). Summing over \(z\) leaves
exactly \(x\in U^b\), with
\[
 b=S+1-k=t-2+(S-q),\qquad
 b-\ell=a_H-k=(c_0-5)/2.
\]
Thus \(b=t-2,t,t+1\) for \(S=q,q+2,q+3\), respectively.
In each case \(1\le\ell\le b\le k\le a_H\) and
\(\ell+a_H=S+1\). We show that \(F_1=F_2\) on \(U^b\).

Write the mutual distance as at most \(q-M\), with \(M\)
growing. The two second monics differ at displacement order
at least \(\mu=\min(a_H,c_0+M)\), by the companion distance
or the common ordinary group. In particular \(\mu>c_0+4\)
once \(M>4\). For \(x=1+x_i\), \(v_{K_s}(x_i)=l\ge t-2\),
write \(M_j\) for the multiplication matrix of the transferred
increment and put \(D_j=M_i-M_j\). The multiplier quotient is
ordinary even below the middle grade, since
\[
 v+l-a_H\ \ge\ (c_0-11)/2>0 .
\]
The phase \(\psi^\circ(-c_jx_i)\) cancels the linear
term in the formula for \(\theta_j\). The normalized second
laws agree from \(t-2\). It remains to compare
\(\tr_H(\gamma_j D_j M_j(1+M_j)^{-1})\).
The differences of \(\gamma_j,M_j,D_j\) between the two
second columns have grades at least \(-r+\mu,l+\mu,l+\mu\),
respectively, by the affine companion matrices. The inverse
difference has grade at least \(l+\mu\) by the resolvent
identity. Thus the matrix difference in the trace has grade
at least
\[
 -r+2l+\mu\ \ge\ \mu-c_0-4>0 .
\]
Its trace is killed by the ground additive character. This
proves the required equality of summands. By
Lemma~\ref{lem:two-Fourier} the two normalized transforms
are equal and nonzero for every allowed \(\zeta'\),
including the trivial one. Only the first-column factors
remain in the change of the ratio, giving
\eqref{eq:calculation-297} with the indicated inverse.

\proofstep{2}{A common polynomial for exterior tests}\hypertarget{proofstep:6964069}{}  We use \(d=2a_0+2\) of Lemma~\ref{calcs:F4.3}. We record the range of the restriction argument.
Write \(w=S_F(T,T\kappa_H)-m\) and \(p_H=m-c_0=R+c_0/2\).
For any probe \(A\) of contact \(h=S_F(T,A)-m<p_H\), and
\(R_\lambda=\Ind_{H/F}(\nu/\lambda)\) with
\(h(\lambda)<r/2\), we have
\[
 S_F(A,R_\lambda)=S_F(T,R_\lambda)=2J+r=m+p_H .
\]
Indeed use \eqref{eq:calculation-248} at \(T\), then the strict
triangle rule. Thus \(U_A=A_H/\nu\) has odd Swan \(r\) and
is irreducible, by the split-input bound in
Lemma~\ref{calcs:F4.3}. Restriction of the self-pair gives
\[
 r=S_H(U_A,U_A)=m+S_F(A\kappa_H,A)-4J,
\]
so the twist distance stays \(w\). For two such probes of
mutual distance \(l=S_F(A,A')-m\) the same induction formula
gives
\[
 S_H(U_A,U_{A'})-r
 = l+S_F(A\kappa_H,A')-m-w
 \le\max(l,2l-w)
\]
with equality for \(l>w\). In particular at \(d\), which lies
strictly between \(R+1\) and \(p_H\), the distance to \(U\),
hence to \(V_s\), is \(2d-w=q+3\). A further compact label
change through \(d/2\) gives residual distance at most
\(\max(d/2,d-w)\). Since \(d=R+3/2,\ t=R-w/2\), the two margins are
\[
 t-2-d/2=\frac{2(R-w)-11}{4},\qquad
 t-2-(d-w)=\frac{w-7}{2}.
\]
Both grow under dilation since \(R>w>0\). Consequently the two residual inputs may use the same monic in \eqref{eq:calculation-297}, so the measured argument \eqref{eq:calculation-289} is independent of every extra first-label change through \(t+2\). This holds also at zero. The generic compact polynomial \(A_s,B_s\) of \eqref{eq:calculation-290} may therefore be used simultaneously for every change. Indeed, for each fixed generic parameter use the
same two distinct nonzero leading digits at order \(v\)
as in Step~2 of Lemma~\ref{calcs:F4.3}. At either probe the
additional test labels through \(d/2\) leave its residual
monic available unchanged, by the strict margin just proved.
Hence \eqref{eq:calculation-297} gives identical variations for
all first labels, including residue and valuation changes.
By the complete generic comparison the two readings of
\eqref{eq:calculation-289} are common. They fix the recursive
data by \eqref{eq:calculation-290}. This is a pointwise assertion
for every extra label at the same parameter, with no need to
interpolate the extra labels.

At zero use Proposition~\ref{calc:255xk} separately for \(Y\)
and \(Y_\zeta\). At each probe the two tests before and after
an additional test-label change have identical exterior Swan
\(2m+2d\). The sign in \eqref{eq:calculation-295} therefore
cancels in each reading. Thus the visible digits in
\eqref{eq:calculation-290} are common here too, even if the
least geometric self-twist for \(Y_\zeta\) has changed.

To cover the missing digits at zero repeat just these two
readings over the tame field \(\varpi_9^9=\varpi\). By
Lemma~\ref{calc:255xj} the actual inverses lift at the given
mark, the residual change lifts by norm through \(9t\), and
the unperturbed normalized agreement above \(9t\) is preserved
by the norm calculation of \eqref{eq:calculation-210}.
Use the two successive totally ramified cubics, with trace
characters at each step. The same \(H\) after base change gives
the inducing expressions by Mackey. In a nonnormal step the
two labels of \(V,V_\zeta\) receive the same valuation sign,
which cancels in their quotient. For the normalized laws the
trace of an increment of grade \(l>9t\) rounds above \(t\),
and the affine error in products of two increments has grade
at least \(2l+9c_0>9r\). For both inputs the common minimizing mark lifts and
\(9m\le9u<18m,\ 18L<9u\). The ramification condition in
Proposition~\ref{calc:255xk} is unchanged, since
\(9m-4e_{F_9}=9(m-4e_F)\). This invocation needs no minimality of the break
of the inducing extension for the changed input. Take fresh
probes at
\[
 v_9=(9\delta-3)/2,\qquad d_9=9m-v_9=(9u+3)/2 .
\]
Here \(v_9\) is odd and below \((9m+1)/2\), \(d_9\) is even,
\(9R<d_9<9p_H\), and \(2v_9<9\delta\).
The residual distance is \(9q+3\) and the two margins above
remain positive with \(d_9,9w,9t\). Prescribe the labels
above \(d_9/2\) at the two new displacements and vary them by
the full dual through \(d_9/2\) over this field. Indeed
\(2(d_9/2+1)+v_9=9m+2\) and
\(d_9+2\ge(9m+1)/2\). No surjectivity of norm pullback on
characters is used. At each input separately
the common exterior sign cancels between the two readings
at a fixed displacement. Thus the same ratio calculation,
now with equal exterior Swans \(18m+2d_9\),
gives equal readings through
\[
 2v_9+d_9/2=9(\delta+a_0),\qquad
 v_9+d_9/2=9((\delta-1)/2+a_0)+6
\]
for \(A,B\), respectively. In the embedded presentation
\(b_9=\varpi_9^{-4}b,\ y_9=y\), affine orders scale by nine.
The next possible differences downstairs have relative orders
at least \(a_0+1,a_0+1/2\), both above \(u/4\).
Thus the original presentations can use the same polynomial by
the recursive precision calculation of
Proposition~\ref{calc:255ta} and Lemma~\ref{calc:255vc}.
Use the specialization for the unchanged input from
Lemma~\ref{calcs:F4.3}, adding its fixed tails to the common
visible digits. This works in every further residue extension.

\proofstep{3}{Regularizing the minimizing argument}\hypertarget{proofstep:6966171}{}  Write \(y_s^2=A_s(b_s)+B_s(b_s)y_s\), \(f(b_s)=\varpi y_s\). The original minimizing argument \(1-C(b)/y\) cannot simply be held as this same expression through the jump. Take the affine \(X\) given by \(X(z)=C(z)/A_0(z)\), and set
\(C_s=\operatorname{rem}_{f}(A_s X).\)
Then \(C_0=C\), and exactly
\begin{equation}\label{eq:calculation-298}
\fitmath{.86\linewidth}{\frac{C_s(b_s)}{y_s}
                =X(b_s)(y_s-B_s(b_s))-\varpi A_{s,1}X_1 ,}
\end{equation}
where subscripts 1 denote linear coefficients. For \(C\ne0\) put \(e=v_E C(z)\ge m-h\). Then
\(v_E X(z)=e-\delta\), and multiplication modulo \(f\)
gives \(v_E C_s(z)=e-2\) generically and \(e\) at zero.
In the filtration of Lemma~\ref{calcs:F4.3} the product
on the right of \eqref{eq:calculation-298} has weight at least
\[
 2(e-\delta)+\delta-2=2e-\delta-2\ge u-2h-2 .
\]
For the scalar correction use \(2v_F P_1\ge v_E P(z)-1\)
for any affine \(P\). Its weight is at least
\(4+2(\delta-3)+2(e-\delta-1)=2e-4\).
Both bounds grow under dilation. These coordinates therefore
require no inverse of the disappearing digit. The resulting
test has distance at most \(\max(a_0,m-e+2)\le h+2\)
from \(T\), allowing the free lower labels in the common
ordinary group. When \(C=0\) one can use the original test. In particular their residual inputs have distance below \(q\) from \(U\) with growing margin. Choose their monics \(g_{Z_s}\) normalized relative to \(U\) down to grade \(t-2\), using \eqref{eq:calculation-196} and \eqref{eq:calculation-248}; use \(g_U\) at \(U\). Indeed if the mutual distance is at most \(q-M\)
with \(M\) growing, put \(a_H=(r+1)/2\). We have
\(2(t-2)\ge a_H\) and
\(2(t-2)+\min(a_H,r-q+M)>r\), since \(t\ge c_0\ge13\).
These are the two bounds for \eqref{eq:calculation-196}.
The recovery of the residual data in
Lemma~\ref{calcs:F2.24} uses precisely the constant
contacts with all \(R_\lambda\) proved in Step~2 and the
known determinant \((\det Q_s)_H\nu^{-2}\). The leading
norm digit is fixed since the residual distance to \(U\)
is strictly below \(r\).

For clarity, when prescribing the polynomial itself we choose
the label, with a given specialization. For odd Swan \(m'\)
and \(a'=(m'+1)/2\), let \(v'\) be a lower bound on the
displacement order, truncated at \(a'\). At an agreement
grade \(b'\le a'\) satisfying \(2b'\ge a'\),
\(2b'+v'>m'\), start with a regular extension of the ordinary
law specializing to the given one. By the polar calculation of
\eqref{eq:calculation-196} the quotient of the desired and
current normalized laws on grade \(b'\) is additive and
trivial from \(a'\). It is therefore multiplicative on these
units, since products of two increments reach \(a'\).
Extend this correction regularly, specializing to the trivial
character, by Lemma~\ref{calcs:F1.21}. This leaves the
prescribed polynomial unchanged. We specify the grades at one scale.
For \(Q_s\) with \(C\ne0\) and for \(f-\varpi B_s\) take
\(m'=m,\ b'=a_0+1\). The respective displacement bounds
are \(\min(a',m-h-2)\) and \((\delta-1)/2\).
The first gives the required strict inequality since
\(R-h\) grows, and the second gives \(2b'+v'=m+1\).
For an exterior test at \(R+1<h'<p_H\), including \(d,d+1\),
take \(b'=\lfloor h'/2\rfloor+1,\ v'=m-h'\). Then
\(2b'+v'-m\) is one or two according to parity. In these
ground calculations \(2b'\ge a'\) follows from \(u\ge m\).
For \(V_s\) use \(m'=r,\ b'=t+2,\ v'=r-q-2\).
Here \(2b'+v'=r+2\) and \(2b'\ge a'\) since \(t\ge c_0\).
At \(C=0\)
retain the given test. Changes through \(b'-1\) preserve the
prescription, in particular those through \(a_0\) at the mark.
For the two induced centres at \(d+1\) in
Lemma~\ref{calcs:F4.3} start with the actual normalized tests
there. Their inducing height \(p=(d+1+L)/2\) is below \(m-i\).
The conjugate height remains \(L\) since \(p-i<L\), so all
changes through \(\lfloor(d+1)/2\rfloor<L\) still come from
the same field by Proposition~\ref{calcs:F3.11}.
At \(V_s\) the extra changes through \(t+2\) can affect
the law on grade \(b'\). We prescribe this grade only for the
unperturbed label and use \eqref{eq:calculation-297} for
the changes.

\proofstep{4}{Transposing through exterior test ratios}\hypertarget{proofstep:6967722}{}  Factor the unit \(1-C_s(b_s)/y_s\) by the last construction of Lemma~\ref{calcs:F4.3}. Only high grades of that construction are needed. Each elementary ratio has the same leading displacement at its two exterior tests of distance \(d\); the extra monomial in the displacement is deeper by a growing margin. Prescribe both labels in normalized agreement with the
mark above \(d/2\), using the centre label at zero correction.
If the difference of the displacements has order \(v+\rho\)
with \(v=m-d\), their distance \(l\) is at most
\(\max(d/2,d-\rho)\). For \(v+\rho<(m+1)/2\) this is the
companion distance. In the common ordinary group the
last-column pairing of \eqref{eq:calculation-196} is trivial
on grades \(j>\max(d/2,d-\rho)\), since
\(j+v+\rho>m\), and the normalized laws agree there.
The same bound with \(\rho=\infty\) applies at zero correction.
Thus \(R-l\) grows. By Step~2 the gap below \(q\) on \(H\)
is at least \(\min(q-l,2(R-l))\), which also grows since
\(q=2R-w\) and \(w<R\). Thus for each such ratio \eqref{eq:calculation-297} applies with \(S=q+3\). To arrange the second monics there, normalize the first of the two residual tests against \(U\) above \((q+3)/2\), then the other against this first one from \(t-2\). Both agree in normalized law against \(V_s\) above \((q+3)/2\). The angular formula applies by \(r-q\) growing, and Lemma~\ref{calcs:F2.24} gives regular coordinates, also as a displacement correction vanishes. The extra labels on \(V_s\) never enter this choice.

For an elementary ratio write \(A_1,A_2\) for the two
exterior tests, in denominator and numerator order. Write
\(\Delta\lambda\) for the new compact field label divided by
the old one, and \(\eta\) for the extra residual label.
In the quotient of the two comparisons at \(A_2,A_1\),
\eqref{eq:calculation-211} and \eqref{eq:calculation-297}
give respectively
\[
 \Delta\lambda\left(\frac{g_{A_2}(\beta_s)}
                             {g_{A_1}(\beta_s)}\right)^{-1},
 \qquad
 \eta\left(\frac{g_{U_{A_2}}(v_s)}
                  {g_{U_{A_1}}(v_s)}\right)^{-1}.
\]
Here the two factors \(\varpi^{-m}\) cancel. Only the
corrections above the first grade occur, so the ratio of
the two \(y_s-C_j(b_s)\) needs no further ground factor.
At zero correction take identical tests and identical
residual representatives, giving one on both sides.
Use the same order for each residual ratio and invert it
whenever the corresponding compact ratio is inverted.
Denote their product by \(B_s^*\). The denominators have
constant exterior order and fixed leading digit. More
precisely, take the minimum \(M\) of the growing residual
gaps \(q-(S_H(U_{A_1},U_{A_2})-r)\) for nonzero corrections.
Indeed a correction of even grade \(l_0\) uses
\(\rho=l_0/2\), and one of odd grade \(l_0+1\) uses
the same \(\rho\) at both centres. Thus for \(C\ne0\)
all nonzero corrections have
\(\rho\ge\lfloor(u-2h-2)/2\rfloor\), so the gap estimate
above is uniform. Write \(\mu=\min(a_H,c_0+M)\) as in Step~1.
A difference of the two unscaled monics evaluated at \(v_s\)
has order at least \(-2r+\mu\), whereas either denominator
has order \(-(r+q+3)\). Hence
\[
 v_{K_s}(B_s^*-1)\ \ge\
       \mu-c_0+3=\min(a_H-c_0,M)+3 .
\]
Indeed each ratio and its inverse satisfy this bound, so
the bound is independent of the number of factors.
An empty product is one. Thus \(B_s^*\) is regular and tends
to one in the sense that the lower bound on its principal
grade grows with the scale. The finite truncation in the original factorization can be taken beyond the recursive cutoff, since the compact label quotient at the common coefficient is trivial there. Lemma~\ref{calc:255aw}, with all non-label terms identical between the two compact inputs, and \eqref{eq:calculation-297} show that the change of the compact field action on \eqref{eq:calculation-298}'s unit is exactly \(\zeta'(B_s^*)\) at every nonzero parameter. At zero this is also true for every \(\zeta\) through \(t\), since \eqref{eq:calculation-295} has the same sign at the two equal-contact probes in every elementary ratio, even if the two arithmetic inputs have different standard signs.

For \(s\ne0\) the minimizing comparison itself is already proved by Proposition~\ref{calcs:F4.2}. In \eqref{eq:calculation-297} keep \(V_s\) in the first
slot and take \(Z_1=U,\ Z_2=Z_s\) in the second slot,
now with \(S=q+2\).
By \eqref{eq:calculation-210} the change of the compact
ratio at \(Q_s\) divided by that at \(T\) is
\(\Delta\lambda(1-C_s(b_s)/y_s)^{-1}\). Thus
\[
 \zeta'(B_s^*)^{-1}
      =\zeta'\big(g_{Z_s}(v_s)/g_U(v_s)\big)^{-1}.
\]
Varying \(\zeta'\) through \(t+2\) gives
\begin{equation}\label{eq:calculation-299}
\fitmath{.86\linewidth}{g_{Z_s}(v_s)-B_s^*g_U(v_s)
                       \in\pp^{-(r+q+2)+t+3}.}
\end{equation}
Indeed the annihilator of these characters is
\(U_{K_s}^{t+3}\), and the two arguments have order
\(-(r+q+2)\). More generally a dual cutoff \(t+e'\)
would give only \(t+e'-1\) relative grades after the
drop at zero. To retain \(t+1\) we use \(e'=2\). The digits in \eqref{eq:calculation-299} are regular before
division, by \eqref{eq:calculation-298} and the exterior
construction. More explicitly, at the fixed precision there
are at most two exterior quotients per corrected grade.
Choose their two initial residues once, independently of \(s\).
In the notation of step~(4) of
Lemma~\ref{calcs:F4.3} the even-grade correction
\(\Delta/C_0\) supplies the new digit, and in the next grade
the multiplier is \((1/a-1/a')Z\). Both operations allow zero correction.
They require no division by the digit being corrected.
The inverse of each normalized residual denominator is a finite
geometric series after its fixed leading digit is removed.
Thus the number of operations and the degree bounds in the two
affine coordinates on \(H[v_s]\) depend only on precision.
No choice of generic parameters common to a growing list of
test identities is needed. Put \(N=-(r+q+2)+t+3\) and write the left side of
\eqref{eq:calculation-299} as \(P_s+Q_s'v_s\) over \(H\).
Since \(v_{K_s}(v_s)=-r\) is odd, membership in
\(\pp_{K_s}^{N}\) is equivalent to the two fixed bounds
\[
 v_H(P_s)\ge\lceil N/2\rceil,\qquad
 v_H(Q_s')\ge\lceil(N+r)/2\rceil .
\]
Indeed the summands have opposite valuation parities.
Every digit below these bounds vanishes for \(s\ne0\).
After clearing inverse Frobenius powers its degree is
bounded at the chosen precision, so it vanishes also
at zero in each sufficiently large residue field.
This specializes \eqref{eq:calculation-299} before division. Since
\(v_{K_0}(g_U(v_0))=-(r+q)\), with \(K_0=H[v_0]\), the
relative error there has order at least
\[
 \bigl(-(r+q+2)+t+3\bigr)+(r+q)=t+1 .
\]
This is exactly the precision read by all characters through
height \(t\). For \(C=0\) the product is empty, so \(B_s^*=1\).
The test \(Q\) can still differ from the mark by a label
through \(a_0\). Its residual distance to \(U\) is at most
\(\max(a_0,2a_0-w)<t-2\) at these scales, by the two growing
gaps in Step~2. We may take \(g_{Z_s}=g_U\) throughout,
retaining the actual second label.
Applying \eqref{eq:calculation-297} at zero with \(S=q\) proves equality of the changes of the two minimizing ratios. The absolute marked comparison is available for each input separately. This proves \eqref{eq:calculation-296} at the scaled inputs. Odd residue and tame descent use Lemma~\ref{calcs:F4.6}, Lemma~\ref{calc:255ve} and the sign assertion of Proposition~\ref{calcs:F4.7}. No change in the absolute scalar sign has been inferred from the minimizing ratio argument.
\end{proof}

\begin{proposition}[All minimizing signs at the critical equality]\label{calcs:F4.9}\label{calc:255xm}
In Proposition~\ref{calc:255xk} all individual minimizing comparisons hold, and all marked inverses of a fixed arithmetic input are identical. This includes the critical equality \(\delta=3\min(i,J)\).
\end{proposition}
\begin{proof}
The proof chooses the jump of Lemma~\ref{calc:255xl} so that the apparent singular factors on the two testing fields are the same determinant evaluation.

We apply Lemma~\ref{calcs:F4.8}, including \(L>R/2\) and its cofinal scales. Denote the unscaled monics of the residual compact coefficients by \(g_U,g_{V_s},g_{Z_s}\) over \(H\); the letter \(v_s\) denotes the coefficient of \(V_s\) here. Let \(z_U\) be the coefficient of \(U\). In the choice of \(V_s\) change the whole affine difference as follows, with \(s\) the residue parameter:
\begin{equation}\label{eq:calculation-300}
\fitmath{.86\linewidth}{D=g_{V_0}-g_U,\quad a(s)=1+[s]/\varpi_H,\quad
     n(s)=N_{H/F}a(s),\qquad g_{V_s}=g_U+a(s)D.}
\end{equation}
Thus \(a(0)=n(0)=1\). At every other point
\(v_H a(s)=v_F n(s)=-1\). In fact
\[
 n(s)=1+[s]\Tr_{H/F}(\varpi_H^{-1})+
                [s]^2/N_{H/F}(\varpi_H).
\]
The trace ideal gives
\(v_F\Tr_{H/F}(\varpi_H^{-1})\ge\lfloor J/2\rfloor\).
Thus \(\varpi n(s)\) is regular at zero and has nonzero
residue off zero. We keep \(a(s),n(s)\) in the calculations
until the determinant factors cancel. In the normalized
quadratic coordinates the two terms of the affine difference
\(D\) have opposite valuation parities. Its leading weight
\(c_0=r-q\) is odd, hence belongs to the linear term.
Multiplication by \(a(s)\) lowers both weights by two off
zero. The linear term still leads, now at \(c_0-2\).
The norm leading coefficient stays fixed, and the regular normalized extension above \(t+1\) is available with the specified original label at zero. At the free exterior probes the residual distance
\(2h-w\) is at least \(q+3\). Their leading displacement
therefore survives the whole change. The two-grade
calculation of Lemma~\ref{calcs:F4.8} uses exactly this
strict inequality and the regular extension of the label.
In particular it gives \eqref{eq:calculation-299} for
\eqref{eq:calculation-300}. When repeating the two-probe comparison in a further tower one can again jump by two there, since the comparison of the special digits is independent of the choice of the jump.

\proofstep{1}{Normalizing the constant coefficient \(A_s\)}\hypertarget{proofstep:6973443}{}  There is a choice of the common compact polynomial in Lemma~\ref{calcs:F4.8} with
\begin{equation}\label{eq:calculation-301}
\fitmath{.86\linewidth}{A_s=n(s) A_0}
\end{equation}
exactly. Indeed take additional compact labels \(\alpha\) at \(T\) through \(a_0=\lfloor R/2\rfloor=\lfloor(R+1)/2\rfloor\) in the scales \(u=4a_0+1\). Include the tame and valuation actions. The corresponding residual quadratic has the same monic \(g_U\), with a label quotient \(\alpha_H^*\) of height \(\le\max(a_0,2a_0-w)<t\) by the two Mackey terms. Its restriction to \(H^\times\) is \((\alpha|_{F^\times})\circ N_{H/F}\) by determinants. In the arithmetic ratio at this change the constant phases and angular factors cancel, leaving
\begin{equation*}
\fitmath{.987\linewidth}{\alpha_H^*(g_{V_s}(z_U))
                  = \alpha(n(s))\,\alpha_H^*(g_{V_0}(z_U)).}
\end{equation*}
Indeed \(g_{V_s}(z_U)=a(s)D(z_U)\) and
\(\alpha_H^*(a(s))=\alpha(n(s))\). In passing from the
conductor-one character to the trace character, the added
determinant ratio for this twist depends on \(\alpha_H^*\)
but is independent of \(s\). It cancels on dividing by
the reading at zero. On the compact side \eqref{calc:262a}
evaluates \(\alpha\) at \(-\varpi^{-2m}A_s(z)\).
The signed comparisons are known generically by
Proposition~\ref{calc:255xf} and at zero by the prescribing
field, since \(a_0<L\). Consequently
\[
 \alpha\left(\frac{A_s(z)}{n(s) A_0(z)}\right)=1
             \quad\text{for every }\alpha\text{ through }a_0 .
\]
Their common kernel is \(U_E^{a_0+1}\), including the
residue and valuation tests. For \(s\ne0\) the denominator
has order \(\delta-2\), so
\[
 v_E\big(A_s(z)-n(s) A_0(z)\big)\ge
             \delta-2+a_0+1 .
\]
This fixes the entire generic precision of
\eqref{eq:calculation-290}. The exact choice in \eqref{eq:calculation-301} is regular, and has the correct special value. Retain \(B_s\) from Lemma~\ref{calcs:F4.8}.
The last measured order of \(A_s\) in the generic affine
basis is \((\delta-2)+a_0=2v+a_0+1\). This computation uses the
unperturbed label of \(V_s\) alone. By the simultaneous
readings of Step~2 of Lemma~\ref{calcs:F4.8}, the resulting
exact choice is available also for every extra label through
\(t+2\), even when it changes the middle sum. Make this choice
before constructing \(C_s\), factoring the unit and forming
\(B_s^*\) in that lemma, so \eqref{eq:calculation-299} is
obtained with these very representatives.

\proofstep{2}{The ground testing argument}\hypertarget{proofstep:6975239}{}  Take a given minimizing test at the scaled inputs of Lemma~\ref{calcs:F4.8} with growing gap to \(R\). In \eqref{eq:calculation-298} we now have exactly \(C_s=n(s) C\). Thus for the ground test at \(z_{C_s}\), the monic argument of its label in \eqref{eq:calculation-210} is
\begin{equation*}
\fitmath{.86\linewidth}{-\varpi^{-2m} n(s)\,(A_0+B_s C-n(s) C^2)(z_{C_s}).}
\end{equation*}
Indeed evaluating the quartic monic of \eqref{calc:254a} at
\(z_{C_s}\) gives
\(\varpi^2(C_s^2-B_sC_s-A_s)(z_{C_s})\) before the
coefficient rescaling. This accounts for the minus sign.
Write \(v_{C_s}\) for the quadratic order at
\(z_{C_s}\). Affine orders are unchanged by transfer.
For \(C\ne0\), using \(v_E C\ge m-h\) gives
\[
 \begin{aligned}
 v_{C_s}(B_s C)-\delta&\ge R-h-1/2,\\
 v_{C_s}(n(s) C^2)-\delta&\ge 2(R-h)-2 .
 \end{aligned}
\]
Both lower bounds grow. Thus after removing \(n(s)\)
the order and leading digit are fixed, also when \(C=0\). Consequently the only possible nonregular evaluation on this side in the ratio by the mark is
\begin{equation}\label{eq:calculation-303}
\fitmath{.86\linewidth}{(\det Q_s/\det T)(n(s)).}
\end{equation}
We use the actual transported labels of the ground tests, including any prescribed specialization. For the compact quartic field action on \(1-C_s(b_s)/y_s\) use \eqref{eq:calculation-298} and the exterior generation there, now for the values themselves. At a generic point these are the values by Proposition~\ref{calcs:F4.2}; at zero they are the values by Proposition~\ref{calcs:F4.7}, since the generating ratios involve only contacts of the same Swan. The construction of Lemma~\ref{calcs:F4.3} is regular at zero on these arguments starting in growing grades. Thus \eqref{eq:calculation-303} accounts also for the whole compact expression after its trace phase and the principal action are included.

\proofstep{3}{The residual testing argument}\hypertarget{proofstep:6976782}{}  The product \(B_s^*\) in Lemma~\ref{calcs:F4.8} is a regular unit at \(v_s\). We use the finite product itself, with any fixed precision beyond those used there. In \eqref{eq:calculation-299} replace \(g_{Z_s}\) by the monic \(\widetilde g_{Z_s}\) specified by
\begin{equation}\label{eq:calculation-304}
\fitmath{.86\linewidth}{\widetilde g_{Z_s}(v_s)= B_s^*\,g_U(v_s).}
\end{equation}
Explicitly put \(K_s=H[v_s]\) and write
\[
 B_s^*g_U(v_s)-g_{Z_s}(v_s)=e_0+e_1v_s .
\]
Add \(e_0+e_1X\) to \(g_{Z_s}(X)\). The operation is
regular in the fixed affine coordinates. Since \(r\)
is odd, the order of this error is exactly
\[
 \min(2v_H e_0,\,2v_H e_1-r)\ \ge\
                 -(r+q+2)+t+3 .
\]
The inequality is \eqref{eq:calculation-299}, valid also
at zero. Normalized displacement weight is this order
plus \(2r\), hence at least \(r-t+1\), exceeding
\(a_H=(r+1)/2\) by \((c_0+1)/2\).
The same bound holds on evaluation at the old second
coefficient by the parity formula. Thus this is a change
of ordinary representative of the same quadratic class.
Its last-column pairing is trivial from grade \(t\)
since \(r-t+1+t>r\). After the transport of
\eqref{eq:calculation-196} the agreement with \(U\)
originally imposed from \(t-2\) therefore still holds
from \(t\). This retains the middle grade \(t+1\) off
zero and \(t\) at zero. There is no angular discrepancy in the two ratios: at distance \(q\) or \(q+2\) the second inputs have identical normalized actions on the middle grade and their leading displacements from \(V_s\) coincide. Formula \eqref{eq:calculation-90} gives the same summand there, including the matrix correction.

By \eqref{eq:calculation-300} we have \(g_U(v_s)=-a(s)D(v_s)\). Hence \eqref{eq:calculation-304} gives the coefficientwise identity
\begin{equation}\label{eq:calculation-305}
\fitmath{.86\linewidth}{\widetilde g_{Z_s}-g_U=a(s) E_s,\qquad
        E_s=-\operatorname{rem}_{g_{V_s}}\big((B_s^*-1)D\big),}
\end{equation}
where a representative of \(B_s^*\) in the affine basis is used. No division by \(a(s)\) is used in forming \(E_s\). At the corrected coefficient \(\widetilde z_s\) one obtains
\begin{equation*}
\fitmath{.987\linewidth}{g_{V_s}(\widetilde z_s)
                          =a(s)(D-E_s)(\widetilde z_s).}
\end{equation*}
In the affine parity formula above, \(D(v_s)\) has
order \(-(r+q)\) and fixed leading digit. On evaluating
\eqref{eq:calculation-305} at \(v_s\) one gets
\[
 v_{K_s}E_s(v_s)\ \ge\ -(r+q)+v_{K_s}(B_s^*-1).
\]
The last term grows with the scale by Step~4 of
Lemma~\ref{calcs:F4.8}. Affine parity gives the same bound
at \(\widetilde z_s\). Hence the argument after removal
of \(a(s)\) has fixed order and leading digit. The first-label ratio in \eqref{eq:calculation-89} is now an evaluation at \(B_s^*\) by \eqref{eq:calculation-304}, which is regular. The only possible nonregular second-label evaluation after division by the mark is therefore
\begin{equation}\label{eq:calculation-306}
\fitmath{.86\linewidth}{(\det Z_s/\det U)(a(s))
                    =(\det Q_s/\det T)(N_{H/F}a(s)).}
\end{equation}
Indeed \(Z_s=(Q_s)_H/\nu\) and \(U=T_H/\nu\), so
their determinant quotient on \(H^\times\) is the
pullback of \(\det Q_s/\det T\) by the norm. It occurs
with positive exponent on both sides, because the second
label in \eqref{eq:calculation-89} and the ground test
label in \eqref{eq:calculation-210} are in the numerator.
The induction constants and the fixed additive rescaling
on \(H\) introduce only regular factors. In particular one does not need regularity of a character at the element \(1+[s]/\varpi_H\) across its change of order.

Cancel \eqref{eq:calculation-303} against \eqref{eq:calculation-306}. Both sides of the desired comparison of ratios are now regular trace phases up to the same fixed normalizations. They coincide for \(s\ne0\) by Proposition~\ref{calcs:F4.2}. Apply
Lemma~\ref{lem:bounded-diff} in each sufficiently large residue
field at the fixed working scale. The two expressions therefore
agree at zero. This proves the absolute comparison at the given test since the marked value is fixed. The argument works for arbitrary label choices including the case \(C=0\); the common extra determinant in \eqref{eq:calculation-303}, \eqref{eq:calculation-306} must be retained even in that case.

Finally, work over the odd auxiliary fields of Proposition~\ref{calcs:F4.7}, choosing one mark with \(L>R/2\) there by Proposition~\ref{calc:255wh} if needed. The proof gives the entire minimum for its inverse. Every other marked inverse differs at most by an unramified quadratic twist and is correct at its own mark. Since the minimizing Swan is odd, this twist must be trivial. The individual signs descend by Lemma~\ref{calc:255xj}, Proposition~\ref{calc:255vt} and the signs already proved in Proposition~\ref{calcs:F4.7}. Thus the marked inverses agree on the ground field. The fixed-mark bijections now give the unmarked two-sided inverse and exhaustion on these nonsplit classes. Indeed the minimizing locus is common by the conductors, so either composition can be evaluated at the same mark, and the independence just proved identifies the other composition at every mark. The scalar saturations use Proposition~\ref{calc:255vy}. The outstanding sign in \eqref{eq:calculation-295} concerns the standard and its exterior consequences; it has not been evaluated here.
\end{proof}

\subsection{The standard sign and removal of odd powers}

\begin{proposition}[The absolute standard sign]\label{calcs:F4.10}\label{calc:255xn}
Under the hypotheses of Proposition~\ref{calc:255xk} we have
\({\sigma(Y)=1.}\)
Thus all the exterior factors in \eqref{eq:calculation-295} agree individually as well.
\end{proposition}
\begin{proof}
Here is a proof using the jump Proposition~\ref{calc:255xm} and the product of the two tests associated to the quadratic equation \eqref{calc:254a}. The two angular sums in this product need not separately specialize. We determine the product by finite Fourier inversion on three unit grades.

\proofstep{1}{The regular family at critical equality}\hypertarget{proofstep:6982048}{}  It suffices to treat the critical equality. We use the same auxiliary field, mark, scaling, notations and regular family as in Lemma~\ref{calc:255xl}, Proposition~\ref{calcs:F4.9}, with \(L>R/2,\ u=4a_0+1,\ t=q/2\), and all strict original margins large. In particular
\begin{equation*}
\fitmath{.987\linewidth}{g_{V_s}=g_U+a(s)D,\quad a(s)=1+[s]/\varpi_H,\quad
        n(s)=N_{H/F}a(s),\quad A_s=n(s) A_0 .}
\end{equation*}
Write \(K_s=H[v_s]\) and \(\mathfrak u_s^l=1+\pp_{K_s}^l\). We use \(g\) for unscaled monics and \(f\) for the original quadratic equation of the ground compact uniformizer \(z\). In the ground quartic let \(y_s=f(b_s)/\varpi\), and write \(\beta_s\) for the quartic coefficient. The exterior action \(\lambda_s^e\) is the true field action for \(s\ne0\), and at zero is the one recovered from the exterior by Lemma~\ref{calc:255xg}. It is regular on the generators there. In particular at zero it agrees with the action on ground elements and on \(U_D^2\), with just the possible sign on \(b_0\) still at issue. Put
\(P_s=\varpi^{-2m}A_0(b_s) .\)
This element has fixed quartic order \(2\delta-8m=-4m-2u\), congruent to two modulo four. On the punctured line multiplication by \(n(s)\) lowers this order by four, as required for two factors each of Swan \(2m+u+2\). Its affine leading term is linear, since \(v_E A_0(z)=\delta\) is odd. It is a ground multiple of \(b_s\) times a unit in the subgroup of Lemma~\ref{calcs:F4.3}, and \(\lambda_s^e(P_s)\) is regular across zero. Here \(P_s\) denotes an element, not an inducing field.

Take as second test \(Q_s\) the normalized one with polynomial
\(f-\varpi B_s .\)
Choose its label as in Step~3 of
Lemma~\ref{calcs:F4.8} with \(b'=a_0+1\). Indeed
\(v_E B_s\ge(\delta-1)/2\) off zero and
\(v_E B_0\ge(\delta+1)/2\) at zero. Thus
\(2b'+(\delta-1)/2=m+1\) and \(2b'\ge(m+1)/2\).
The two cutoffs \(\lfloor R/2\rfloor,\lfloor(R+1)/2\rfloor\)
are both \(a_0\). Let \(h_s=S_F(T,Q_s)-m\).
The polynomial distance or the common-group pairing gives
\(h_s\le\max(a_0,m-v_E B_s)\), also for \(B_s=0\).
In particular
\[
 h_s\le R+1/2<R+1\quad(s\ne0),\qquad
 h_0\le R-1/2<R .
\]
This proves minimality at the respective conductors.
By \eqref{calc:262a} and \eqref{eq:calculation-210} the product of its compact value and that at \(T\) uses, in the denominator, the field action at
\begin{equation}\label{eq:calculation-307}
\fitmath{.86\linewidth}{\varpi^{-2m}y_s(y_s-B_s(b_s))=n(s)P_s.}
\end{equation}
The testing arguments in the numerator are \(-\varpi^{-2m} n(s) A_0\) at the two quadratic uniformizers. Thus, with \(\lambda_s^e\) in the product, the only factor to remove for regular specialization on this side is
\begin{equation}\label{eq:calculation-308}
\fitmath{.86\linewidth}{\frac{\det T(n(s))\det Q_s(n(s))}
                        {\det Y_s(n(s))}.}
\end{equation}
The other evaluations have fixed leading digits and the additive phases are regular. We shall prove the product comparison with this exterior action at zero.

\proofstep{2}{Transposing elements of valuation \(2\bmod4\)}\hypertarget{proofstep:6984732}{}  For \(s\ne0\) use all extra label characters \(\zeta\) of \(V_s\) trivial on \(\mathfrak u_s^{t+3}\), with arbitrary residue and valuation actions. They have a common compact polynomial by Lemma~\ref{calcs:F4.8}, including the exact choice \(A_s=n(s) A_0\). There is a regular \(K_s^\times\)-argument \(\Theta_s\), of fixed order and fixed leading digit across zero, such that the product of the two normalized residual roots
\begin{equation*}
\fitmath{.987\linewidth}{w_H(V_s U^\vee,\psi_H^\circ)\,
     w_H(V_s Z_s^\vee,\psi_H^\circ),\qquad Z_s=(Q_s)_H/\nu ,}
\end{equation*}
changes by
\begin{equation}\label{eq:calculation-309}
\fitmath{.86\linewidth}{\zeta(n(s)\Theta_s)^{-1}}
\end{equation}
under that label change for \(s\ne0\). We explain why \eqref{eq:calculation-309} can be obtained regularly without assuming a formula for the two angular terms.

We use a single exterior probe with affine displacement \(C_{\rm out}=\varpi^k A_0\) of odd quadratic order \(v_{\rm out}\) such that
\(R<h_{\rm out}=m-v_{\rm out}<p_H\)
with both gaps growing. Take an even integer within one of
\((R+p_H)/2\). Both gaps then grow since \(p_H-R=c_0/2\),
and \(k=(m-h_{\rm out}-\delta)/2\) is integral. We use a fixed normalized test there. Its compact argument is a fixed ground multiple of
\(P_s(1-y_s/C_{\rm out}(b_s)).\)
Write \(Q_{\rm out}\) for the probe, \(g_{\rm out}\)
for its monic and \(X_s=1-y_s/C_{\rm out}(b_s)\). Then
\[
 g_{\rm out}(\beta_s)=d_0P_sX_s,\qquad
 d_0=-\varpi^{m+k}.
\]
In the filtration of Lemma~\ref{calcs:F4.3},
\(X_s-1\) has weight at least
\(\delta-2-2v_{\rm out}=2(h_{\rm out}-R)-2\), growing
with the scale. The inverse of the affine denominator is
regular after removing its order, by the same inversion of
\(b_s^2/\varpi\) as there. Let \(\Delta\lambda\) denote
the new compact field label divided by the old one. Factor
\(X_s\) to the recursive cutoff as in Step~4 of
Lemma~\ref{calcs:F4.8}. Taking the corresponding residual
ratios in the same order gives a regular principal unit
\(D_s^*\) of \(K_s\), independent of the extra label, with
\(\Delta\lambda(X_s)=\zeta(D_s^*)\) generically. This uses
only pairs of probes at distance \(d\) with matching leading
displacement and hence with the growing mutual margin of that
step.

Put \(U_{\rm out}=(Q_{\rm out})_H/\nu\) and
\(G_{\rm out}=g_{U_{\rm out}}(v_s)\), normalizing the
second monic against \(U\) above \((2h_{\rm out}-w)/2\).
By the restriction calculation of Step~2 of
Lemma~\ref{calcs:F4.8} its distance from \(U\) is
\(2h_{\rm out}-w<r\). This exceeds \(q+2\) by a growing
margin, so the evaluation has fixed order
\(-(r+2h_{\rm out}-w)\) and fixed leading digit through
zero. Its half-distance exceeds \(t+2\), so in
\eqref{eq:calculation-89} neither the normalized agreement nor
the angular factor is affected by any of our extra labels.

Write \(\psi_F\circ\Tr_{H/F}=\psi_H^\circ(c\,\cdot)\).
The different exponent \(J+1\) gives \(v_Hc=J\).
The change of determinant of \(V_s\) is
\(\zeta|_{H^\times}\) and the second tensor factor has
dimension two, giving \(c_\psi=c^2\).
Thus, including this additive rescaling, the complete generic
comparison and \eqref{eq:calculation-211} at the single
probe give
\[
 \Delta\lambda(d_0P_sX_s)^{-1}=\zeta(c_\psi/G_{\rm out}).
\]
The induction constants stay fixed. By transfer the change
of \(\det Y_s\), hence of the compact centre, is
\(\zeta|_{F^\times}\). Consequently
\[
 \Delta\lambda(P_s)=
 \zeta\big(G_{\rm out}/(c_\psi d_0D_s^*)\big).
\]
For the product at \(T,Q_s\), the compact change is
\(\Delta\lambda(n(s)P_s)^{-1}\) by \eqref{eq:calculation-307}.
Each normalized residual root acquires the additional
factor \(\zeta(c_\psi)\) when read with the trace
character. Thus the change for the two conductor-one
roots is
\[
 \frac{\Delta\lambda(n(s)P_s)^{-1}}{\zeta(c_\psi)^2}
 =\zeta\left(\frac{d_0D_s^*}{n(s) c_\psi G_{\rm out}}\right).
\]
This proves \eqref{eq:calculation-309} with
\(\Theta_s=c_\psi G_{\rm out}/(d_0D_s^*)\). In particular
one copy of \(c_\psi\) remains in \(\Theta_s\). Using
\(r=2m+w-4J,\ q=u-w,\ 2k=m-h_{\rm out}-\delta\), we obtain
\[
 \begin{aligned}
 v_{K_s}\Theta_s
  &=4J-(r+2h_{\rm out}-w)-4(m+k)\\
  &=4J-r+w-2m-2u=-2(r+q).
 \end{aligned}
\]
All quantities defining \(\Theta_s\) are regular with fixed
order and leading digit. The calculation includes arbitrary
residue and valuation actions and never divides by the
changing \(a(s)\) or \(n(s)\).

\proofstep{3}{Placing the second column}\hypertarget{proofstep:6987837}{}  Write \(l_s=S_H(U,Z_s)-r\).
By Step~2 of Lemma~\ref{calcs:F4.8} and Step~1 above,
\[
 l_s\le\max(h_s,2h_s-w)\le
 \begin{cases}
 q+1 & s\ne0,\\
 q-1 & s=0 .
 \end{cases}
\]
Here \(q=2R-w\) and \(R-w\) grows. The strict triangle
rule therefore gives the same distance \(S\) from \(V_s\)
to both second inputs, \(q+2\) off zero and \(q\) at zero.
Use \eqref{eq:calculation-248} to recover the monic of
\(Z_s\), normalized against \(U\) from grade \(t+1\).
Indeed its displacement order truncated at \(a_H=(r+1)/2\)
is at least \(c_0-1\). Thus \(2(t+1)+c_0-1=r+1\) and
\(2(t+1)\ge a_H\), as required by
\eqref{eq:calculation-196}. The normalized labels of \(U,V_s\) agree from \(t+2\) generically and from \(t+1\) at zero. These bounds suffice for the original form of \eqref{eq:calculation-89}, \eqref{eq:calculation-90}.

For the extra characters through height \(t\), neither generic middle sum changes. Thus \eqref{eq:calculation-309} implies
\begin{equation}\label{eq:calculation-310}
\fitmath{.86\linewidth}{g_U(v_s)g_{Z_s}(v_s)
                       \equiv n(s)\Theta_s
                                   \pmod{\mathfrak u_s^{t+1}}}
\end{equation}
multiplicatively. In particular \(\Theta_s\) has order \(-2(r+q)\), since \(n(s)\) has \(K_s\)-order \(-4\) on the punctured line. Choose the exact second monic \(\widetilde g_{Z_s}\) by
\begin{equation}\label{eq:calculation-311}
\fitmath{.86\linewidth}{\widetilde g_{Z_s}(v_s)
                         =-\overline{a(s)}\,\Theta_s/D(v_s),}
\end{equation}
where the bar is conjugation over \(F\) in \(H\). This is a regular affine specification even at zero, since \(D(v_s)\) has fixed order \(-(r+q)\) and leading digit. In fact multiplication gives
\[
 g_U(v_s)\widetilde g_{Z_s}(v_s)
  =(-a(s)D(v_s))\frac{-\overline{a(s)}\Theta_s}{D(v_s)}
  =n(s)\Theta_s .
\]
This is an exact equality at every parameter, including
zero, without dividing by the changing \(a(s)\).

For \(s\ne0\) the difference of the two second monics
at \(v_s\) has order at least \(-(r+q+2)+t+1\) by
\eqref{eq:calculation-310}. Equivalently its displacement
weight is at least \(r-t-1\). The bound extends to zero
by specializing the two affine coefficients separately,
as in \eqref{eq:calculation-299}. Its excess over the
ordinary cutoff \(a_H\) is \((c_0-3)/2>0\), so it preserves
the quadratic class. The last-column pairing is trivial
on grade \(t+2\) because \(r-t-1+t+2=r+1\). At \(t+1\)
this sum is only \(r\). Thus at zero the argument supplies
no ordinary law for the corrected summand on \(U^{t+1}\).
We recover that law from the product below.
Transport the second label by the ordinary correction of Lemma~\ref{calcs:F1.21}. In particular all its principal evaluations are regular. Let \(\widetilde z_s\) denote its new coefficient. Writing
\begin{equation*}
\fitmath{.987\linewidth}{\widetilde g_{Z_s}-g_{V_s}=\overline{a(s)} E_s,\qquad
       E_s=\operatorname{rem}_{g_{V_s}}(-\Theta_s/D)}
\end{equation*}
uses the affine inverse in \(K_s\); it is regular with fixed argument order. We have \(g_{V_s}(\widetilde z_s)=-\overline{a(s)} E_s(\widetilde z_s)\). Its factor after removing \(\overline{a(s)}\) has fixed leading digit, by affine valuation parity.

\proofstep{4}{Comparing the normalized unit sums}\hypertarget{proofstep:6990610}{}  We use the two integrals in the verification of \eqref{eq:calculation-89}, \eqref{eq:calculation-90} before the last ordinary averaging. Write \(F_1(x),F_2(x)\) for the two unit summands at the multiplier \(x\) in the first field \(K_s\), divided by their values at 1. Thus \(F_j(1)=1\) and both have absolute value one for unitary data. The quotient of the integral by the column evaluations and the trace phase in \eqref{eq:calculation-89} is given by this sum with its self-dual normalization. Specifically the inverse-column description immediately after \eqref{calc:270d} sums over all of \(U^{a-v}/U^a\), in the local letters there. Its cell phases and the commutator identity only use the ordinary subgroup of the two fixed quadratic types. The extra first-label character is trivial on this ordinary subgroup, so the cell description still applies before choosing the last stationary grade. The formula before averaging uses the character on the intersecting multipliers and the additive phase at the displacement, and requires no assumption on the last middle digit. Here is the regular expression for those summands.
Use \(i\) for the first field, \(j\) for either second
field, \(M_j=M_j(x_j)\) for multiplication by the
transferred increment, and \(D_x=M_i(x_i)-M_j(x_j)\).
For \(v_{K_s}(x_i)\ge t\) we have
\[
 r-S+t\ \ge\ r-t-2\ \ge\ (r+1)/2 .
\]
The multiplier quotient is therefore ordinary.
As in Step~1 of Lemma~\ref{calcs:F4.8}, the linear phase
of the column cancels that of the character quotient,
giving on this whole group
\[
 F_j(1+x_i)=\frac{\mathcal Q_j(x)}{\mathcal Q_i(x)}
  \psi_H^\circ\!\left(-\tr_H
     \big(\gamma_j D_x M_j(1+M_j)^{-1}\big)\right).
\]
The \(\mathcal Q\)'s here use the fixed conductor-one
character on \(H\) in their raw trace normalizations.
The matrix before the inverse has grade at least
\(2t-S\ge-2\), and the inverse unit can be expanded to
fixed precision. Thus the expression is regular through
the jump, including on the grade where the corrected
second law is not yet known to agree. It involves no
inverse of the leading displacement.

Put \(a=(r+1)/2,\ v=r-S,\ \ell=a-v\)
at distance \(S\). The two multiplier actions restrict to
characters on \(U^\ell\): the matrix difference reaches grade
\(v+\ell=a\), and the conjugation error in the second action
has order at least \(2+v+2\lfloor\ell/2\rfloor\ge a+1\).
For \(j=1,2\) let \(\theta_j\) be the first multiplier
character divided by the corresponding second one, both
read on the first field multipliers. We use \(U\) and the
corrected representative of \(Z_s\), respectively. Even
when the two tests coincide, the second occurrence may use
its own representative by the ordinary transport in Step~3.
The inverse-column calculation following \eqref{calc:270d} gives
\[
 F_j(x)=\theta_j(x)^{-1}\psi(-c_j(x-1)),\qquad v_{K_s}(c_j)=-S,
\]
with \(\psi\) of conductor ideal \(\pp_{K_s}\). The ordinary
law on \(U^a\) makes the sum over \(U^\ell/U^a\) well defined
with normalization \(|U^\ell/U^a|^{-1/2}\).

Apply Lemma~\ref{calc:255xp} below with
\[
 S_1=2t+2,\quad S_0=2t,\quad b=t,\quad
 k_1=t+3,\quad k_0=t+1,\qquad a=(r+1)/2 .
\]
Here \(r=2t+c_0\), where after scaling \(13\le c_0\le r/3\).
In particular \(1\le\ell_0=t+(1-c_0)/2\) and
\(\ell_1=\ell_0+2\le t\). The generic ordinary laws hold on
\(\mathfrak u_s^{t+3}\), and the first special law holds on
\(\mathfrak u_0^{t+1}\) by the original normalized agreement.
At each generic parameter every character of
\(\mathfrak u_s^t/\mathfrak u_s^{t+3}\) extends to an allowed
\(\zeta\), by extension from a subgroup of the finite unit
quotient and free choice on a uniformizer. Keep the same
representatives \eqref{eq:calculation-311} for all these
characters. Each summand at \(x\) acquires
\(\zeta(x)^{-1}\), since the extra label is trivial on
the ordinary subgroup.
Let \(I_j(\zeta)\) denote the normalized angular transforms.
The exact column product in \eqref{eq:calculation-311}
absorbs all of \eqref{eq:calculation-309}, so generically
\[
 I_1(\zeta)I_2(\zeta)=I_1(1)I_2(1).
\]
Both ordinary laws on \(\mathfrak u_s^{t+3}\) reduce
these transforms to the full dual of
\(\mathfrak u_s^t/\mathfrak u_s^{t+3}\).
The transforms have absolute value one by
Lemma~\ref{lem:two-Fourier}. Thus \(I_2\) is a constant
times \(\overline{I_1}\). Inverting on this finite group
gives \(F_2(x)=I_1(1)I_2(1)\overline{F_1(x^{-1})}\)
there. At \(x=1\) the constant is one. This fixes the
sign of the product before specialization.

Only the identity of the untwisted summands is transported
to zero. In fixed affine coordinates on \(\mathfrak u_s^t\)
the inverse of \(1+z\) is given by \(1-z+z^2\)
modulo \(\pp_{K_s}^{a}\), since \(3t\ge a\).
The denominator \(1+M_j(x_j)\) is handled by the same
finite expansion. Lemma~\ref{calc:255xp} therefore gives
\begin{equation}\label{eq:calculation-312}
 F_1(x)F_2(x^{-1})=1\qquad(x\in\mathfrak u_s^t)
\end{equation}
also at \(s=0\), and both normalized angular products are one.
Indeed on \(\mathfrak u_0^{t+1}\) the first summand
is one, forcing the second to be one there as well.
The special Fourier quotient is now
\(\mathfrak u_0^t/\mathfrak u_0^{t+1}\), with the same
inverse-conjugacy relation. No comparison of the sizes of
the two sums across the jump is needed.

\proofstep{5}{Matching determinant factors at specialization}\hypertarget{proofstep:6994439}{}  The first-label argument in the product is now \(n(s)\Theta_s\). The two second-label arguments have scalar factors \(a(s)\) and \(\overline{a(s)}\) respectively. Thus after \eqref{eq:calculation-312}, in addition to regular phases and field evaluations of fixed leading terms, the arithmetic side contains only
\begin{equation*}
\fitmath{.987\linewidth}{\frac{\det U(a(s))\det Z_s(\overline{a(s)})}{\det V_s(n(s))}
       =\frac{\det T(n(s))\det Q_s(n(s))}
                       {\nu(n(s))^2\det V_s(n(s))}
       =\frac{\det T(n(s))\det Q_s(n(s))}{\det Y_s(n(s))} .}
\end{equation*}
Indeed
\(\det U=(\det T\circ N_{H/F})\nu^{-2}\) and
\(\det Z_s=(\det Q_s\circ N_{H/F})\nu^{-2}\).
Both \(a(s)\) and \(\overline{a(s)}\) have norm \(n(s)\), and their product
is \(n(s)\), so the two factors from \(\nu\) multiply to
\(\nu(n(s))^{-2}\). The permutation character in the
determinant of the induction of \(\nu V_s\) occurs squared,
leaving \(\det Y_s=(\nu^2\det V_s)|_{F^\times}\). The displayed factor is exactly \eqref{eq:calculation-308}. The additive rescalings and the induction constants in the products are fixed or regular. Cancel this common factor and specialize the resulting signed identity from \(s\ne0\) to zero as in Proposition~\ref{calcs:F4.9}.

At zero Proposition~\ref{calcs:F4.9} gives the product
comparison with the true field action \(\lambda_0\).
Specialization gives it with \(\lambda_0^e\) as well.
Since \(n(0)=1\) and the remaining factors are
identical and nonzero, this proves
\((\lambda_0^e/\lambda_0)(P_0)=1\).
Write \(A_0(X)=A_{0,0}+A_{0,1}X\).
Its odd quadratic order \(\delta\) gives
\[
 P_0=\varpi^{-2m}A_{0,1}b_0
          \left(1+\frac{A_{0,0}}{A_{0,1}b_0}\right),
 \qquad v_{D_0}\!\left(\frac{A_{0,0}}{A_{0,1}b_0}\right)\ge2 ,
\]
where \(D_0=F[b_0]\). Indeed the two quartic orders are
\(0\) and \(2\) modulo four, with the linear term leading.
The quotient is trivial on \(F^\times U_{D_0}^2\) by
Proposition~\ref{calcs:F4.7}, so it is one at \(b_0\).
This is exactly \(\sigma(Y)=1\). Its descent uses an odd
power of a sign as in Proposition~\ref{calcs:F4.7}, after
the marked identifications of Proposition~\ref{calcs:F4.9}.

\proofstep{6}{Precision across the conductor change}\hypertarget{proofstep:6996156}{}  The actual-family regularity and fixed-mark lifting inputs are those of Lemma~\ref{calc:255wa}, Proposition~\ref{calc:255xf}, Lemma~\ref{calc:255xj}; the following bounds concern their use at the conductor change. In the positive second presentation of Proposition~\ref{calcs:F4.2}, \(B_k\) is odd, \(p_{H_1}=L_k+B_k>R=L_k+B_k/2\), and \(w_1=B_k<R\); the residual distance \(2L_k\) exceeds the conjugate height \(2L_k-B_k\), excluding the same-field alternative by the odd total Swan. At the scales \(u\equiv1\bmod4\) of Lemma~\ref{calc:255xg}, put \(v=(\delta-3)/2,\ d=(u+3)/2\), so \(v\) is odd and \(d\) even. At a further scale \(n=4k+1\), the new jump by two has \(v_n=nv+6k,\ d_n=nd-6k\), so \eqref{eq:calculation-291} exceeds the embedded target precisions by \(9k-2\) for \(A\) and \(3k-1\) for \(B\). At \(n=9\), the cutoff used in Lemma~\ref{calc:255xi} satisfies \(9\delta+\lfloor9u/4\rfloor-2=9(\delta+\lfloor u/4\rfloor)\), and its \(B\)-cutoff exceeds \(9\lfloor\delta/2+u/4\rfloor\) by six. Regularity of those probe ratios is proved separately in Lemma~\ref{calcs:F4.5}. For the dual comparison of
\eqref{eq:calculation-297} the usable displacement gain is
\(M'=\min(M,(r+1)/2-c_0)\) for a mutual distance at
most \(q-M\). The trace error on \(U^{t-2}\) has grade
at least \(M'-4>0\). Both entries in the minimum grow
under scaling since \(t\ge c_0\). The two extra grades
give relative precision \(t+1\) in
\eqref{eq:calculation-299}. For the product comparison
the weaker precision in \eqref{eq:calculation-310} suffices
only after recovering the missing ordinary law by
\eqref{eq:calculation-312}. The two raw additive shifts
together contribute \(8J\) in \(K_s\)-order.
The filtration, norm, collision and trace-pole arguments remain those proved in Lemmas~\ref{calcs:F4.3}--\ref{calcs:F4.5}; the conclusions for all markings use the common presentations and actual restrictions in Proposition~\ref{calc:255xk}, Proposition~\ref{calc:255xm}.
\end{proof}

\begin{lemma}[Specialization of the angular Fourier comparisons]\label{calcs:F4.11}\label{calc:255xp}
Let \(S_1>S_0\) be the generic and special distances in a
residue family. Put
\[
 b=\lceil S_0/2\rceil,\quad k_i=S_i+1-b,\quad
 \ell_i=S_i+1-a,\qquad 1\le\ell_0\le\ell_1\le b.
\]
At distance \(S_i\) use the two sums of
Lemma~\ref{lem:two-Fourier}, with unitary multiplier characters,
on \(U^{\ell_i}/U^a\). Denote their normalized summands before
twisting by \(F_1,F_2\), so \(F_j(1)=1\). Assume the following.
\begin{enumerate}
\item Generically both \(F_j\) are one on \(U^{k_1}\) and
the quotient or product of transforms is independent of the
twist for all characters trivial on \(U^{k_1}\).
\item At the special point \(F_1\) is one on \(U^{k_0}\).
\item In fixed lattice coordinates on \(U^b\) the summands
are regular trace phases with the uniform bounds of
Lemma~\ref{lem:bounded-diff}. The generic comparison holds
outside a bounded number of parameters in each of the large
residue fields under consideration.
\end{enumerate}
Then the corresponding quotient or product at the special point
is one for all characters trivial on \(U^{k_0}\).
\end{lemma}
\begin{proof}
\proofstep{1}{Specialization through a drop in distance}\hypertarget{proofstep:7001038}{}
At either distance \(\ell_i\le b\le k_i\le a\) and
\(b+k_i=S_i+1\). Generically Lemma~\ref{lem:two-Fourier}
gives, on \(U^b\),
\[
 F_2(x)=F_1(x)\quad\text{or}\quad
 F_2(x)=\overline{F_1(x^{-1})},
\]
respectively. Choose the coordinates of \(x-1\) in the fixed
lattice modulo grade \(a\), lifting any special tuple by the
same digits at every parameter. Inversion is a finite geometric
series at this precision. Both sides are therefore regular
trace phases with the stated uniform bounds, including for
\(x^{-1}\). By Lemma~\ref{lem:bounded-diff} each such tuple
satisfies the same identity at the special point. Only the
untwisted summands on \(U^b\) enter this argument. The twist
characters used for Fourier inversion may be chosen separately
in each generic fiber. This specializes functions on a fixed
lattice even though the two Fourier quotients have different
orders.

\proofstep{2}{Duality at the two distance levels}\hypertarget{proofstep:7003218}{}
At the special point restriction to \(U^{k_0}\subset U^b\)
gives \(F_2=1\) there, since \(F_1=1\) there. Both ordinary
laws are now available. Apply the converse direction of
Lemma~\ref{lem:two-Fourier} with \((\ell_0,b,k_0,a)\).
The constant is one by the normalization at the identity.
\end{proof}

\begin{lemma}[Removal of odd powers and uniqueness at specialization]\label{calcs:F4.12}\label{calc:255xq}
Let \(d=2\) or \(4\), and let two ordinary odd-Swan inputs of rank \(d\) have the same determinant and Swan \(N\). In rank four use the construction of Proposition~\ref{calcs:D6.1}, with \(N\ge9\) in this application. Suppose their standard factors at every twist of height less than \(N/d\), including the untwisted value, agree after raising to a fixed odd power, and the same holds in the compatible cofinal towers of Lemma~\ref{calc:255ve} with the actual embedded coefficients and norm lifts. Then the inputs are equal. No coprimality with the residue multiplicative order is required. 

For the nonsplit specialization, fix a pair \(P,P'\) as
in Proposition~\ref{calc:255vb} over one field of residue
size at least four, with \(2L+u\ge9\). Suppose a single specialized
realization has the prescribed determinant, minimizing mark,
and the actual signed comparisons for all scalar tests and
inductions from either field of depth at most
\(h_*=\lfloor3m/4\rfloor+1\). Then it is the prescribed
fixed-pair inverse.
\end{lemma}
\begin{proof}
\proofstep{1}{Principal-unit generation at the required precision}\hypertarget{proofstep:7005118}{}  Put \(D=N/d\), and write \(n\) for the common odd power.
For this part of the proof a single compatible tower from
the hypothesis suffices. Choose one of odd total degree \(M\),
ramification index \(r\ge 2d(d-1)\) and at least \(d+1\)
nonzero residue classes. We use the untwisted values and,
upstairs, the twists of the single height \(h=\lfloor rD\rfloor\).

To check generation put \(c_r=rN-dh\), so
\(1\le c_r\le d-1\) and \((c_r,d)=1\). In Step~1 of
Proposition~\ref{calc:255un} take \(T=\pi^{-h}/G\), of
grade \(c_r\) in the coefficient field. An embedded principal
unit \(1+y\) has \(v(y/T)\ge r-c_r>(d-1)c_r\).
The \(d\) powers \(1,T,\ldots,T^{d-1}\) have distinct grades
modulo \(d\), so every coordinate of \(y/T\) is divisible
by \(\pi\). The Vandermonde derivative there is a unit.
Thus Hensel lifting gives \(1+y\) as a quotient of products
of \(1-z/G\) with \(v(z)=-h\). This needs only the indicated
unit calculation, independently of the descent in that
proposition.

\proofstep{2}{Removing an odd power}\hypertarget{proofstep:7006672}{}
Let \(M_i(Z)=N_{D_i/F}(Z-G_i)\) for the two coefficient
fields \(D_i\) over the ground field, here denoted by \(F\).
With ordinary coefficient \(C=-z\) the scalar norm argument
is \(M_i(z)\) since \(d\) is even. In the chosen tower put
\begin{equation*}
\fitmath{.987\linewidth}{h=\lfloor rD\rfloor,\qquad k=\lfloor h/2\rfloor,\qquad
    z=\pi^{-h}u .}
\end{equation*}
Choose \(d+1\) directions \(u\) with
distinct nonzero residues. For each \(z\) use a character of
height \(h<rD\) and ordinary coefficient \(-z\) on \(U^{k+1}\).
Multiplication by any principal character through height \(k\),
extended trivially on residue lifts and the uniformizer, preserves
this coefficient. In \eqref{calc:287c} or the calculation of
\eqref{eq:calculation-83}, the changing factor in the comparison
is its evaluation at \(M_1(z)/M_2(z)\), up to inversion.
Divide the powered comparison for the varied twist by
the one for the unvaried twist. The value of the varying
principal character at this quotient has \(n\)-th power
one. Its order is a power of two, so the value is one.
This step places no restriction on the residue character.

Put \(P_i=M_i/M_i(0)\). Both \(P_i(z)\) are principal units,
since the roots have valuation \(-rD\). The constants have
equal valuation, so \(M_1(z)/M_2(z)\) has the same residue
\(\bar\theta\) in every direction. With \(\theta\) its
Teichm\"uller lift and \(c=\theta M_2(0)/M_1(0)\), character
separation gives
\[
 P_1(\pi^{-h}u)-cP_2(\pi^{-h}u)\in\pp^{k+1}.
\]
Interpolate in \(1,u,\ldots,u^d\). The Vandermonde determinant
is a unit. The constant column gives \(c\equiv1\bmod\pp^{k+1}\);
this removes the undetected residue factor without using a
positive-height test at coefficient zero. Since
\(\pi^{-jh}[Z^j]P_2\) is integral, the other columns give
\[
 v(b_{1j}-b_{2j})\ge (jh+k+1)/r,\qquad
 b_{ij}=[Z^j]P_i,\quad 1\le j\le d,
\]
in the ground valuation. To verify the strict bound at
this one scale, put \(x_j=(j+1/2)D\). For \(1\le j\le d\),
\[
 \begin{aligned}
 r x_j-(jh+k+1)
 &= (j+1/2)c_r/d-(k+1-h/2)\\
 &\le (d+1/2)(d-1)/d-1/2
    =d-1-\frac{1}{2d}<\frac{r}{2d}.
 \end{aligned}
\]
Since \(x_j=(2j+1)N/(2d)\) has odd numerator and even
denominator, \(x_j-\lfloor x_j\rfloor\ge1/(2d)\).
The integral ground valuation is therefore strictly greater
than \(x_j\). This includes the leading coefficient \(j=d\).

By monicity the case \(j=d\) gives
\(v(M_1(0)/M_2(0)-1)>D/2\). Multiplying back yields
\[
 v([Z^j](M_1-M_2))>-(d-j-1/2)D,\qquad 0\le j<d .
\]
Identify the two bases \(1,G_i,\ldots,G_i^{d-1}\) of powers
of the coefficients, using a common sign convention. Their
grades \(-jN\) are distinct modulo \(d\). Only the last columns
of the companion matrices differ. In row \(j\) the difference
has shift strictly greater than
\(-(d-j-1/2)N-jN+(d-1)N=-N/2\).
Thus the ordinary characters coincide. As in Step~4 of
Proposition~\ref{calc:255bm}, a polynomial of degree less than
\(d\) in the two coefficients gives the same multiplicative
coset modulo the ordinary group: in each nonconstant term the
relative gain is at least \((N+1)/2\), and the distinct grades
exclude cancellation. We may present both types at one
coefficient. This identification also works at every odd
tame scale \(r\). Indeed the same basis grades are now
\(-jrN\), still distinct modulo \(d\). The matrix error
has grade at least \(r(1-N)/2\), hence at least
\(1-J_r\) with \(J_r=(rN+1)/2\). Multiplication by an
increment of grade \(J_r\) therefore gives trace in the
conductor ideal. The relative gain for field multipliers
is at least \(r(N+1)/2\ge J_r\). Thus the two inducing
groups and their deep characters agree upstairs as well.

We check that changing to the common coefficient respects
the power law on embedded units. Write \(x_i=p(G_i)\) for
the same ground polynomial of degree \(<d\), with \(x_1\)
a principal unit. Then \(x_2\) is principal as well, and in
the identified bases \(V=x_1x_2^{-1}\) belongs to the ordinary
group. The second inducing character at \(x_1\) is the product
of its field value at \(x_2\) and its ordinary value at \(V\).
Over a tower of degree \(M\), the first factor is raised to
\(M\) by norm. The same holds for the second by the trace
additive character, since the embedded \(V\) is still in the
ordinary group by the preceding grade estimate. Thus the
aligned quotient at \(x_1\) lifts to its \(M\)-th power.

Apply the low scalar formulas at the common coefficient
upstairs, each time dividing by the untwisted value before
comparing. The norm and additive terms cancel. The field-label
quotient at each \(1-z/G_1\) in Step~1 has trivial \(n\)-th
power, hence is one since the argument is principal.
Step~1 gives every embedded principal unit by products and
quotients of these factors. Since \(M\) is odd the aligned
quotient is trivial on principal units below. The centre fixes the residue action
and leaves only a valuation character of order dividing \(d\).
The untwisted value in conductor-one normalization detects its
\(nN\)-th power up to inversion. Since \(\gcd(nN,d)=1\), the
two types agree.

\proofstep{3}{Identifying a specialized solution}\hypertarget{proofstep:7010568}{}
Use the signed identities on a single special fibre
with \(m\ge5\) as required for the fixed pair.
Take the arithmetic output \(Y_1\) of the one
specialized compact realization by Proposition~\ref{calc:255vb},
and let \(Y\) be the prescribed input. Their determinants agree.
Denote the specialized compact realization by \(\Pi_*\).
We only need a bounded part of the first inducing table
and one value at the companion. Write
\[
 T=\Ind_{P/F}\chi,\qquad N=2L+u=2m+u-4i,\qquad
 H_N=\lfloor N/4\rfloor+1 .
\]
In fact \(N=4(m-i)-\delta\) with \(\delta=2m-u>0\) odd, so
\[
 H_N=m-i-\lfloor\delta/4\rfloor\le m-i=\Sw_P\chi .
\]
Take the characters \(\alpha\) of \(P^\times\) of height through
\(H_N\), including the trivial character, subject only to
\(\Sw_P(\chi\alpha)=m-i\). If \(H_N=m-i\), this omits precisely
one leading direction at that height. Indeed on
\(U_P^{m-i}/U_P^{m-i+1}\) it excludes the single restriction
\(\chi^{-1}\). For the scalar twist \(\alpha^{-1}\) below, it
is the direction of \(\chi\). If \(H_N<m-i\), nothing is omitted.

Every \(Q_\alpha=\Ind_{P/F}(\chi\alpha)\) so chosen has depth
exactly \(m/2<h_*\). Above the break \(i\) the upper index
\(x\) over \(F\) becomes \(2x-i\) over \(P\). Both conjugate
lines have last index \(m-i>i\), so the induced representation
has last index \(m/2\). This is a strict half-integer, hence
the induction is irreducible. The given realization compares
\(Y\) with \(\Pi_*\) on these tests.
Propositions~\ref{calcs:F1.26} and~\ref{calc:255vb} compare
\(Y_1\) with the same \(\Pi_*\) on them individually.
No reducible induction or extraction of individual scalars
from a paired product is required.

In the specialization with \(u\equiv1\bmod4\) we can
locate these tests precisely. Put \(j=(u+1)/2\).
As \(L=m-2i\) is odd and \(2L<u\), we have
\(N\equiv3\bmod4\) and \(L\le j-2\).
Writing \(t=\Sw_P\alpha\), Mackey decomposition gives
\[
 S(T,Q_\alpha)-m
   =t+\Sw_P(\alpha\chi/\chi^\sigma)-L .
\]
The conjugate ratio has height \(L\). For \(t\le L\) this
distance is at most \(L\), and for \(t>L\) it is \(2t-L\).
Since \(2H_N-L=j\), all tests below \(H_N\) lie in the
minimizing ball. Those at \(H_N\) have distance exactly
\(j\ge a=(m+1)/2\). A common ordinary group would give
distance at most \(a-1\) by Lemma~\ref{calcs:A2.3}, since the
quotient label kills \(U_E^a\). Thus the companion distance
is \(2+v\le a+1\). Lemma~\ref{calcs:A2.2} gives
\(m+j=4a-2-v\), so \(v=m-j=(\delta-1)/2\).
Only this first distance outside the minimum is needed.

For \(Z=Y|_{W_P}\otimes\chi^{-1}\) and
\(Z_1=Y_1|_{W_P}\otimes\chi^{-1}\), the projection formula
gives \(Y\otimes Q_\alpha^\vee=\Ind_{P/F}(Z\alpha^{-1})\)
and likewise for \(Y_1\). The rank-four induction constants
cancel. Both determinants are
\((\det Y\circ N_{P/F})\chi^{-4}\), so changing the
trace character to a conductor-one character preserves the
equalities. By \eqref{calc:253c} these are irreducible odd
quartics of Swan \(N\). Their scalar factors agree through
\(H_N\) with at most one leading direction omitted at the top.
Changing the additive character merely relabels that direction.
Since \(|k_P|=|k_F|\ge4\), the bounded form proved in
Proposition~\ref{calc:255bm} gives \(Z_1\simeq Z\).
Thus the intertwining line over \(P\) leaves the two
possibilities \(Y_1\simeq Y\) and \(Y_1\simeq Y\kappa_P\).

The companion test \(T'=\Ind_{P'/F}\chi'\) of
\eqref{calc:306a} is common to this marked family and has
depth \(m/2<h_*\). On \(W_{P'}\) the character \(\kappa_P\)
is the nontrivial unramified quadratic, since
\(\kappa_P\kappa_{P'}\) is unramified quadratic and \(P'/F\)
is totally ramified. The shifted restriction at \(T'\) has
Swan \(2L+u\) by \eqref{calc:253c}. Its unramified twist
therefore multiplies the factor by \((-1)^{2L+u}=-1\),
the additive conductor term being a multiple of four.
The induction constants are the same. The signed comparison
at \(T'\) excludes the second extension. Equivalently, when
both restrictions have already been identified, the two
nontrivial extension choices would force an unramified
quadratic self-twist of \(Y\), impossible by wild irreducibility.
Thus \(Y_1\simeq Y\), and Proposition~\ref{calc:255vd}
identifies the compact class.

This identification uses the first inducing table and the
companion value for the same realization in each working field.
For descent, choose the fields of Lemmas~\ref{calcs:F2.1}
and~\ref{calc:255ve}. Their fixed-pair inverses are the actual
lifts. Divide the arithmetic and compact power laws for each
embedded test. An odd degree suffices for a sign, and for a
general quotient use the two coprime degrees over the fixed
auxiliary base. This proves identification and descent over the fixed
auxiliary base. The assertion of the lemma does not require
descent through any preliminary cubic.

\end{proof}

\subsection{Comparison of the individual factors}\label{finish:thm:signs}

\begin{proof}[Proof of Theorem~\ref{thm:signs}]
Chapters~\ref{ch:lower-split} and~\ref{ch:upper-split} treat split
restriction. Suppose \(2L<u\). Use a least-break presentation of the
mark, passing first to the marking cubic in the primitive case.
Write \(i\) for its break, \(L=m-2i,\ R=u/2,\ \delta=2m-u\), all in
the current field. For \(m<4e_F\) we use the local estimates
in steps~(1) and~(2) of the proof of Proposition~\ref{calcs:F5.12}.
These estimates precede the descent to smaller minima.

\proofstep{1}{Specialization at a fixed mark}\hypertarget{proofstep:6739358}{}
When \(u<m\), begin with the relative centre. Two norm probes may
miss the last trace digit if \(u\equiv3\pmod4\). In the notation of
Lemma~\ref{calcs:F3.15}, the missing value is fixed by
\[
 \Omega|_{F^\times}=\det Y/(\det T_0)^2,\qquad
 \Omega(\gamma+C)=w_F(T_0\mu)^2/w_F(Y\mu)
\]
on the indicated scalar shells. The recovery in that lemma and
Proposition~\ref{calcs:F3.16} give the minimizing, scalar,
unequal-depth and distinct-leading comparisons.
Proposition~\ref{calcs:F3.17} treats the remaining contacts
\(R<S_F(T,Q)-m<m\). This settles the lower range.

Suppose \(m\le u<2m\). We specify the order of the choices
in the specialization argument. Work first over a field \(K\)
where the required inductions are defined, including any
preliminary cubic extensions. At the cubic of a primitive
mark use Proposition~\ref{calcs:F2.17}, with the choice in
the nonnormal case settled by Proposition~\ref{calcs:F2.26}.
At a further cubic the mark is induced and
Proposition~\ref{calcs:F2.8} applies. Fix the resulting
marked pair over \(K\) by Proposition~\ref{prop:fixedmark}.
Choose a bound \(H\) for the depths of the tests to be
compared over \(K\), and put \(h_*(x)=\lfloor3x/4\rfloor+1\).
We may include all tame twists of the tests, since unramified
variation is given by the conductors. Choose the ramification
index \(r\) as in Lemma~\ref{calcs:F2.1}, with the required
congruence on \(ru\). Include \(K\) and its unramified
quadratic extension in the list of base fields, also for the
last residue enlargement. At this scale use the bound
\[
                 \max\{rH,h_*(rm)\}.
\]
Indeed the embedded tests have depth at most \(rH\) by tame
restriction. The second bound suffices to identify the specialized
class over the new field. In particular,
\(h_*(rm)\) alone need not cover the lifts of the tests
through \(h_*(m)\).

Include all local scalar tests and both local inducing tables
through this bound. The tests used for identification are free
to vary over the working field, even when their labels are
not norm lifts. Fix the precision for these depths and then
enlarge the residue field. We may take the last unramified
degree to be an odd prime larger than all the exclusions of
Lemma~\ref{calcs:F1.30} over the field just obtained. This
step preserves the depths and the congruence on \(ru\).
For Lemma~\ref{calcs:F4.1} impose \(ru\equiv1\bmod4\)
in the letters over \(K\). The towers in Proposition~\ref{calcs:F2.32} can be chosen
independently, since the common coefficient is obtained over
the field of the given marks.
The generic assertion is simultaneous for all the tests at
the chosen bound. In the strict case of step~(2) it follows
from the split comparison or the induction in
Proposition~\ref{calcs:F4.2}. When there are two successive
deformations, specialize the inner family first. At the distinguished
parameter the product law on the generators is specialized along with
the test identities. The same character therefore realizes
the two tables. Step~(3) of Lemma~\ref{calcs:F4.12} identifies
this realization with the fixed-pair inverse. The twists
used there have height at most \(\lfloor N/4\rfloor+1\) over
the inducing field of the working scale, with \(N\) the
odd Swan there. Omitting the possible cancelling direction,
the induced tests are irreducible of depth \(rm/2\) on the
base of that scale. The first two
steps of that lemma concern the separate odd-power comparison.

By Lemma~\ref{calcs:F1.30} the identified inverse is the
lift of the given inverse over \(K\). Hence, for each embedded
test, the signed quotient upstairs is a power of the same
quotient over \(K\), independently of the working field.
For an induction from the unramified quadratic, use the
scalar comparison over that field and
Proposition~\ref{calcs:F2.26} as in step~(4) of the proof of
Proposition~\ref{calcs:F4.2}. The odd degrees are unchanged
after forming the compositum with the unramified quadratic.
Repeat the construction excluding the prime divisors of the
first total degree. The two exponents are coprime over \(K\).
Any shared preliminary cubic is treated separately by step~(4)
of the proof of Proposition~\ref{calcs:F4.2}.

\proofstep{2}{The strict inequality}\hypertarget{proofstep:6742402}{}
Proposition~\ref{calcs:F4.2} applies if \(3j_{\min}<\delta\).
The induction there is independent of the successive tame scales.
Indeed for a presentation with \(j<i,\ g=\delta-3j>0\), take an
odd \(k\) after dilation with
\[
 j<k<\min(i,j+g/6),\qquad B_k=4k-\delta<j .
\]
The generic change is split if \(B_k<0\). Otherwise
Lemmas~\ref{calcs:F3.13} and~\ref{calcs:F3.14} give a second
presentation and
\[
 \delta-3B_k=4g-12(k-j)>2g .
\]
Thus the positive ratio \(g/\delta\), unchanged by dilation,
more than doubles at each such change and is at most one.
Specialization in step~(1) returns the comparison to the
original mark. The other relative positions of the breaks in
Proposition~\ref{calcs:F4.2} leave only
\(\delta=3\min(i,j_{\min})\).

\proofstep{3}{Crossing a change of conductor}\hypertarget{proofstep:6744562}{} 
At equality use a mark with \(L>R/2\), comparing recursive
coefficients by Proposition~\ref{calcs:F2.32} when the mark changes.
The variation in Lemma~\ref{calcs:F4.3} changes the minimum
by two. The exterior tests, meaning those outside the moving
minimizing ball, still recover a polynomial and a character.
The two exterior probes and the second dilation there verify
the two last coefficient bounds. The induced tensor has odd
Swan although the inducing line has even Swan. This distinction
sets the conductor shift. The possible collision on the
remaining grade in Lemma~\ref{calcs:F4.4} is $x\mapsto c_2x^2+c_1x$ with
$c_1c_2\ne0$. Its kernel has two elements, so the ambiguity is
one binary character. The trace variation of Lemma~\ref{calcs:F4.5} rules
out the nontrivial action on principal units. We obtain a
single sign $\sigma(Y)=w_F(Y)/w_F(\Pi)$, and Lemma~\ref{calcs:F4.6} and Proposition~\ref{calcs:F4.7}
give, for every exterior test,
\begin{equation}\label{eq:exteriorsign}
              J_Y(Q)/J_\Pi(Q)=
                    \sigma(Y)^{\Sw(Y\otimes Q^\vee)/2}.
\end{equation}
The exponent is integral by \eqref{eq:ball} for quadratic
tests and by the scalar depth formula for characters.

Here is why the tame translates needed in this descent are
available before the last sign has been determined. At a field
of the actual presentation, take an exterior test and all its
tame changes. They have the same Swan. At positive contact
\(h>R\) they also have the same gap \(h-R\), which after
dilation can be made greater than \(3/2\) for all of them.
The exterior comparison in step~(2) of
Proposition~\ref{calcs:F4.7} therefore applies to the entire
family at the working scale. For the freely chosen dilations
of Lemma~\ref{calcs:F2.1} the two coprime degrees over the
fixed auxiliary base give two coprime powers of the
\emph{square} of each discrepancy equal to one. This gives
the signs required in step~(4) of Proposition~\ref{calcs:F4.2},
including for the standard. Any common preliminary odd step
is descended by that argument with all tame changes at its
upper field, separately from the coprime dilations.

On the minimum the first use is for two compact inverses.
Once both markings are induced their quotient upstairs is
the effect of at most an unramified quadratic twist by
step~(3) of Proposition~\ref{calcs:F4.7}. Hence it is the
same sign at every tame translate by odd Swan. For a primitive
test made induced over its cubic, write the lifted test as
\(\Ind_{P/K}\chi\). Every tame translate there is
\(\Ind_{P/K}(\chi(\xi\circ N_{P/K}))\) and is still minimizing.
The induced comparison thus gives the required signs for all
\(\xi\) before descent. Neither application presupposes the
individual minimizing equalities.

For a minimizing test one varies two extra middle grades.
The ratio calculation of Lemma~\ref{calcs:F4.8} uses the first identity of
Lemma~\ref{lem:two-Fourier}. Specialize the resulting congruence
before dividing by the moving argument. In Proposition~\ref{calcs:F4.9} the entire
residual displacement is multiplied by $a_s$ and the affine
coefficient can be chosen to be $A_s=n_sA_0$, where
$n_s=a_s\bar a_s$ is the ground norm. The two determinant
factors after the quotient calculation cancel. It follows that
the individual minimizing values agree. Here $s$ is the
residue parameter of the family.

\proofstep{4}{The absolute standard sign}\hypertarget{proofstep:6746285}{} 
For the product in Proposition~\ref{calcs:F4.10} take the scale
of Lemma~\ref{calcs:F4.8}, with \(r=2t+c_0\) and
\(13\le c_0\le r/3\). The data of Lemma~\ref{calcs:F4.11} are
\[
 \begin{aligned}
 S_1&=2t+2,& k_1&=t+3,& \ell_1&=t+(5-c_0)/2,\\
 S_0&=2t,& k_0&=t+1,& \ell_0&=\ell_1-2 .
 \end{aligned}
\]
Here \(b=t\) and \(t\ge c_0\), so \(1\le\ell_0\le\ell_1\le b\).
The full three-grade comparison gives
\(f_{2,s}(x)=\overline{f_{1,s}(x^{-1})}\) on \(U^t\).
Specialize this identity on \(U^t\). At zero the first summand
factors through \(U^t/U^{t+1}\), so the second is one on
\(U^{t+1}\) as well. Only now do we use the smaller transform.
Its normalized product is one by Lemma~\ref{lem:two-Fourier}.

The two second-label arguments have scalar factors $a_s$ and
$\bar a_s$. Their product contributes precisely
\[
             \frac{\det T_0(n_s)\det Q_s(n_s)}{\det Y_s(n_s)}
\]
by the determinant formula for quadratic induction. The same
factor occurs in the compact product. After cancellation the
regular identities specialize. The minimizing comparisons
have already identified the product with the two compact
values. Thus the exterior and actual field actions agree at
\(P_0=\varpi^{-2m}A_0(b_0)\), of order \(-2(2m+u)\). Their remaining ratio is trivial on the prescribed units
and centre, and the leading monomial of $P_0$ has order two
modulo four, with residual unit in $U_D^2$ as computed in
Proposition~\ref{calcs:F4.10}. Its value detects exactly $\sigma(Y)$. Hence
$\sigma(Y)=1$ in \eqref{eq:exteriorsign}. This fixes the sign
without choosing a square root.

For clarity, the specializations at a fixed scale give the
signed identities in that field. Two coprime comparison degrees
in step~(1) suffice over the field of the inducing presentation.
For a shared preliminary odd step use the tame variations in
step~(4) of Proposition~\ref{calcs:F4.2} in the upper range,
and the descent in Propositions~\ref{calcs:F3.16}
and~\ref{calcs:F3.17} in the lower range. In particular once
the discrepancy is a sign, its odd power is the sign itself.
This gives the assertion over the original field.
\end{proof}

\section{The two small even minima}\label{sec:medge}\runningguide{Part \thepart\quad\S\thesection\qquad The two small even minima}

\begin{theorem}[The two smallest even minima]\label{thm:medge}
For $m=3$ and $m=1$ the even construction is bijective with
matching determinant and individual signed factors.
\end{theorem}

At $m=3$ a suitable odd tame extension allows us to use the
construction at larger minima in the cases not covered by the
split comparison. At $m=1$ we recover the type from the Swan-two
data. We treat both descents below and conclude in
\S\ref{finish:thm:medge}.

\subsection{Lifting a minimizing presentation}\label{app:F5}

The marked comparison is first applied for odd $m\ge5$. For $m=3$ the descent uses an invariant presentation. At $m=1$ the elementary type gives an independent initial class count. The bounded comparison below is a consequence of the unrestricted construction. Its separation argument uses just the compact formulas.

\begin{proposition}[Bounded compact converse in the upper range]\label{calcs:F5.1}\label{calc:255ta}
Let \(m>1\) be odd and \(m\le u<2m\) in \eqref{calc:247a}, with no bound on absolute ramification, different or inducing breaks. The centre, scalar standards of heights \(<m/2\), the minimizing set and its individual signed factors determine the compact quartic.
\end{proposition}
\begin{proof}
In fact the low standards beyond the untwisted one will be used at only one height, in one parity. This complements \eqref{calc:306v}. The proof recovers the entire recursive matrix character before using the field labels. Throughout,
\begin{equation*}
\fitmath{.987\linewidth}{\delta=2m-u=2\nu+1,\quad j=m-\nu,\quad d=\lceil j/2\rceil,\quad
 a=(m+1)/2,\qquad a\le j\le m,\quad d\le a .}
\end{equation*}
We use the graded orders and the notation of \eqref{calc:254a}, \eqref{calc:255a}, Lemma~\ref{calc:255dx}, with \(\Phi_H\) for the character of \(H=(1+\frP_B^j)(1+\frP^{m+1})\).

\proofstep{1}{Last-column normalization of the field action}\hypertarget{proofstep:7017068}{}  Here is a choice that also controls the full field action.
Represent the inverse additive ratio on \(\pp_E^d\), trivial on
\(\pp_E^a\), by \(t\) at \(\psi_E^\circ\), with \(v_Et\ge1-a\).
Write \(p(z)=\varpi^a zt\) in the affine basis \(1,z\).
On the two \(E\)-coordinate blocks of \eqref{calc:254b} take
\(\partial=\diag(e_{12},e_{12})\) and put
\[
 b'=b+p(b)\partial,\quad
 \Delta=\varpi^{-a}p(b)\partial,\quad \beta'=\beta+\Delta .
\]
Since \(v_Dp(b)\ge m+5\) and \(\partial\) lowers grade by
two, \(\Delta\) has grade at least \(1-m\).
For \(X\in\frP_B^j\) we have
\[
 \psi_F(\tr_F(\Delta X))=\psi_E^\circ(t\,\tr_E X).
\]
In fact replacing \(b\) by \(Z=M_z\) in \(p\) has error
of relative grade at least \(\delta\), invisible since
\(1-m+\delta+j>0\). The identity now follows from
\(\tr_F(e_{12} M_c)=\Tr_{E/F}(c/f'(z))\) on each block.

The same correction gives a stronger congruence for lifting.
Put \(y'=f(b')/\varpi\). Since
\(Z\partial+\partial Z-(\Tr z)\partial=I\), we obtain
\[
 y'\equiv y+p(b)/\varpi \pmod{\frP^{m+1+\delta}} .
\]
Indeed in the linear term factor \(p(b)\) to the left
before replacing \(b\) by \(Z\) in the anticommutator.
This gains \(\delta\) grades in the error. The quadratic term
after division by \(\varpi\) has grade at least
\(2m+2>m+1+\delta\). Compare the powers \(1,b',y',b'y'\)
with \(1,b,y+p(b)/\varpi,b(y+p(b)/\varpi)\).
The latter orders \(0,2,\delta,\delta+2\) are distinct modulo
four, including \(\delta=m\). Each corresponding difference
has relative grade at least \(m+1\). Hence the same bound
holds on every nonzero linear combination. This identifies
the two multiplicative sets modulo \(1+\frP^{m+1}\).

\proofstep{2}{Fixing the recursive label}\hypertarget{proofstep:7018189}{}  At a fixed maximizing \(f\) we can use any one ordinary label \(\chi_E\) at \(z\) in comparing two sources, allowing the defining quartic coefficient to change. Here and below the raw \(\psi_E\) is by trace. For any specified \(\beta,\chi_E\), Steps~1--3 of
Proposition~\ref{calcs:E2.1} classify all supercuspidals
containing \(\Phi_H\). In particular, once two prescriptions
give the same \(H,\Phi_H\), each such representation can be
realized at either coefficient. Its full field character is
then read from the extended type, including the sign in
\eqref{calc:257a}.

For a change of the ordinary \(\chi_E\), the ratio on \(\frP_B^j\) is an additive character of \(\tr_E X\), trivial on \(\frP_B^m\), since \(2d\ge j\ge a\) and the quotient label kills \(U_E^a\). Apply Step~1 to its inverse on the trace ideal, giving
\(\beta'=\beta+\Delta\) with \(\Delta\in\frP^{1-m}\). The changes of \(b\) and \(y\) have grades at least \(m+3,m+1\), hence are strictly above \(2,\delta\). Thus \(y'(b')^{-\nu}\) translates the chain by one with the same graded arrows as before, and is Eisenstein. Its centralizer gives the new quartic, and \(b'\) generates that field since \(y'=f(b')/\varpi\). The same \(f\) is maximizing by parity. The two \(z\)-actions agree to relative grade \(\delta\), as both approximate the respective \(b\)'s by \eqref{calc:255b}. They are conjugate by \(1+\frP^\delta\) by matching the actions on two \(E\)-basis vectors of opposite parities. Thus the groups \(H\) agree. On \(\frP_B^j\) use the conjugated \(X\) as the other approximation in \eqref{eq:calculation-85}; its error has grade \(j+\delta\), so the two rightmost factors change just by the prescribed quotient label. The trace change cancels it. The ordinary subgroup is unchanged, proving the claimed normalization. By Lemma~\ref{calc:255q}, a minimizing test in common supplies a common maximizing polynomial, using its ordinary presentation and the same truncated-character argument there.

\proofstep{3}{Transport through all maximizing polynomials}\hypertarget{proofstep:7020937}{}  At fixed \(\beta\) put \(f_h=f+\varpi h\) for an affine \(h\) of \(v_E h(z)\ge\nu+1\). Let \(I:E\to E_h\) identify the affine bases \(1,z\) and \(1,z_h\). It preserves valuation and multiplication to relative precision \(\nu+1\), by the two quadratic equations. Traces of corresponding elements agree to the same relative precision in doubled ground order, by the trace coefficients. We use on \(U_{E_h}^d\) the rule
\begin{equation}\label{eq:calculation-313}
\fitmath{.86\linewidth}{\chi_{E_h}(1+It)\psi_{E_h}(-\gamma_h It)
       =\chi_E(1+t)\psi_E(-\gamma t),\qquad v_E t\ge d.}
\end{equation}
We verify the character prescription independently of the
converse. More generally let \(v_E h(z)\ge v>0\) and replace
\(d\) in the rule by \(r\le a\) with \(2r\ge a\) and
\(2r+v>m\). The affine map preserves products to relative
order \(v\), since the error on \(z^2\) has order at least
\(2+v\), and the trace error on \(z\) has doubled ground
order at least \(1+v\). Write \(Q(t)\) for the right side.
Then \(Q=1\) on grade \(a\) and
\[
 \frac{Q(t+t')}{Q(t)Q(t')}=
 \psi_E\bigl(-\gamma tt'/(1+t+t')\bigr).
\]
Indeed the omitted multiplicative increment has order
at least \(2r\). The phase transfers exactly since
\(2r+v-m>0\), using the same product estimate for inversion.
For clarity, extend the ordinary character on grade \(a\)
of \(E_h\) arbitrarily to grade \(r\). Its normalized
function at \(It\) has this same polar form. The quotient
of the two normalized functions is therefore additive and
trivial on grade \(a\). On transporting it by \(I\) it
is multiplicative in \(1+It\) since \(2r\ge a\). Correcting
the extension by this quotient proves the rule. In particular
take \(r=d,\ v=\nu+1\), since \(2d\ge j\ge a\) and
\(j+\nu=m\). The resulting character extends to the field.

The two recursive groups and characters now coincide. Indeed both \(z\)-actions approximate \(b\) to relative grade \(\delta\). In the common pair of basis vectors \(1,y\) and their respective multiples by \(z,z_h\), transport \(X\in\frP_B^j\) entry by entry by \(I\). This gives error of grade at least \(j+\delta\) by the column argument of Lemma~\ref{calcs:E1.15}: the two bases differ by relative grade \(\delta\), and coefficient multiplication agrees to relative grade \(2(\nu+1)>\delta\) in the quartic grading. The matrix trace \(t\) transfers exactly and the determinant of the increment to order \(j+\nu+1\) over \(E_h\). In \eqref{eq:calculation-85} the two factors following the raw trace are the right side of \eqref{eq:calculation-313} times
\(\psi_E(\gamma\det_E X/(1+t))\). The latter also transfers since \(j+\nu+1>m\). This proves the assertion on generators. It retains the determinant term even for marks of small different. The group \(J\), the extended type and \eqref{calc:257a} can therefore be retained. In particular the same transported label works for both normalized sources, independently of their two quartic polynomials.

\proofstep{4}{Recovering the recursive polynomial}\hypertarget{proofstep:7023213}{}  At each such \(f_h\) change that label by every character trivial on \(U_{E_h}^d\). The recursion is unchanged, so \eqref{calc:262a} reads in the ratios exactly the class of \(-\varpi^{-2m}A_h(z_h)\) modulo \(U_{E_h}^d\), in the notation of Lemma~\ref{calc:255n}. These are all minimizing tests. Write \(\Delta A,\Delta B\) for the differences of the two affine coefficients in \eqref{calc:254a}. First \(h=0\) gives \(v_E\Delta A(z)\ge\delta+d\). By
\(A_h(z_h)=(A-h(B+h))(z_h)\)
a single \(h\) of order \(\nu+1\) now gives \(v_E\Delta B(z)\ge\nu+d\). We use the common companion basis \(1,b,y,by\). Only the last column of the two matrices for \(\beta\) can differ. Its changes from \(A,B\) have matrix grades at least
\(-u+2d,\qquad -u+2d-1 .\)
For odd \(j\) both are at least \(1-j\); the two \(H\)-characters therefore agree. For even \(j\) only the grade \(-j\) could remain, a single arrow from the \(B\)-term. Denote the matrix difference by \(M=\beta'-\beta\).

\proofstep{5}{Detecting the last matrix arrow}\hypertarget{proofstep:7024213}{}  If \(4\mid j\), evaluate the common central character on \(1+x,\ v_Fx=j/4\). The ratio is \(\psi_F(x\tr M)\) by \eqref{eq:calculation-85}. A nonzero grade-\((-j)\) arrow is diagonal and its trace is detected as the residue of \(x\) varies. If \(j\equiv2\bmod4\), use \(h_0=(2m-j)/4\), a positive integer less than \(m/2\). For any \(C\) of valuation \(-h_0\) take a scalar of that ordinary coefficient. Divide \eqref{calc:257b} by the untwisted standard. The field evaluations at \(1+C/\beta\) and \(1+C/\beta'\) are identical: in \eqref{eq:calculation-85} their approximations are the identical \(C/\gamma\) of grade \(j\) with error of grade \(j+\delta\), and the raw trace in both cases is \(4C\). Thus the scalar character must be one on
\begin{equation*}
\fitmath{.987\linewidth}{\frac{\det(\beta'+C)}{\det(\beta+C)}
           =\det(1+(\beta+C)^{-1}M).}
\end{equation*}
The increment has matrix grade at least \(2m-j=4h_0\), so the value is \(\psi_F(C\tr(\beta^{-1}M))\): the higher minors are deeper, and replacing the inverse by \(\beta^{-1}\) gains \(j\). The leading arrow composed with \(\beta^{-1}\) is a single diagonal entry, since \(\beta\) translates the chain by \(-2m\). Varying \(C\) detects every nonzero entry. This rules out the last arrow in both parities.

We have recovered a common \(H,\Phi_H\) at one of the two coefficients. We use the first paragraph to realize both sources there. Their labels differ by a character trivial on \(F^\times U_D^j\), and Proposition~\ref{calc:255l} recovers the remaining character, including valuation, from the signed maximizing probes. Its generation proof applies also at \(u=m\): here \(j=a\), and it uses only the common recursive character on \(H\) and the formula \eqref{calc:262a}. This proves the converse. No arithmetic existence or high-test extension is assumed in this argument.
\end{proof}

\begin{proposition}[Tame lifting of the full upper type]\label{calcs:F5.2}\label{calc:255tb}
Keep \(u\ge m\) as in Proposition~\ref{calc:255ta}. Let \(K/F\) be tame Galois of odd degree \(n=rf\), with
ramification degree \(r\), \(\varpi_K^r=\varpi\), and trace
additive character. For this forward construction we impose
no coprimality condition on \(n\) and \(|k_F|-1\). We use the embedded coefficients \(\beta,\gamma\) and the norm pullbacks of the full two labels \(\lambda_D,\chi_E\) on \(DK,EK\). These give a compact quartic over \(K\) with invariants \(rm,ru\). For every embedded scalar and genuine rank-two restriction, the centred root of this quartic is the \(n\)-th power of the original root. No compact quartic base change is used.
\end{proposition}
\begin{proof}
\proofstep{1}{Ordinariness of the tame lift}\hypertarget{proofstep:7026864}{}  Write \(c=\varpi_K^{-(r-1)/2}\). Then \(b_K=cb,\ z_K=cz,\ y_K=y\), with the polynomial of \(z_K\) obtained by rescaling. In \eqref{calc:254a} \(Y,G\) are unchanged, and the filtered
identification extends by scalars. Since \(f_K(cX)=c^2f(X)\),
the factor \(z_K/f_K'(z_K)=z/f'(z)\) in the normalized
trace character is also unchanged. For \(j_K=(ru+1)/2\), on \(U_{DK}^{j_K}\) the norm of \(1+\ell x\) differs from \(1+\ell(N_{LK/L}(1+x)-1)\) by an error of grade at least \(2j_K+r\delta=2rm+1\), by expanding the product and applying \eqref{calc:255b} to each term involving at least two increments. The ground label kills this error by \eqref{calc:255a}; the ground norm increment has grade \(\ge\lceil j_K/r\rceil=j\). In the two trace terms of \eqref{calc:255a} all products of two or more increments disappear, by \(2j_K>ru\) and \(2j_K+r\delta>2rm\), respectively. Multiplication matrices and their differences in the last term extend by scalars. The test term transfers by transitivity of norm. This proves precisely \eqref{calc:255a} on the new recursive grade. By Proposition~\ref{prop:tamelabel} the lifted quadratic
label gives the true restriction on all of \((EK)^\times\).
Indeed the action of \(\Gal(K/F)\) on its elements has
trivial sign, since every cycle has odd length.

\proofstep{2}{Independence under polynomial and label changes}\hypertarget{proofstep:7028137}{}  We prove the two compatibilities directly with norms.
The calculations in this step also apply to a nonnormal
tame radical and to an unramified quadratic extension.
Use the unsigned quartic norm and the genuine quadratic
mark. The valuation sign in Proposition~\ref{prop:tamelabel}
is trivial on principal units. Work in the normal closure,
which is unramified over \(K\) since it suffices to adjoin
the \(r\)-th roots of unity.

First change the polynomial at fixed \(\beta\). Extend the
affine identification \(I\) of \eqref{eq:calculation-313}
by scalars to \(I_K\). Put \(d_K=\lceil j_K/2\rceil\).
For \(t\in\pp_{EK}^{d_K}\) write
\[
 \begin{aligned}
 T&=N_{EK/E}(1+t)-1=L+H,\qquad L=\Tr_{EK/E}t,\\
 T_h&=N_{E_hK/E_h}(1+I_Kt)-1=I L+H_h .
 \end{aligned}
\]
The linear terms correspond exactly. In quadratic field
orders upstairs the multiplication and trace errors of
\(I_K\) gain \(r(\nu+1)\), by the two quadratic equations
in Step~3 of Proposition~\ref{calcs:F5.1}. Indeed the two
affine weights \(0,r\) are distinct modulo two. Each product
of at least two conjugate increments starts at \(2d_K\).
Thus \(H_h-I(H)\) has order at least
\[
 2d_K+r(\nu+1)\ \ge\ rm+(r+1)/2>rm .
\]
Both norm increments have ground order at least
\(\lceil d_K/r\rceil=d\). Hence \(\chi_{E_h}(1+T_h)
=\chi_{E_h}(1+IT)\). Moreover
\(\psi_{E_h}(\gamma_h I(H))=\psi_E(\gamma H)\),
since the same multiplication and trace estimate applies after
subtracting \(rm\) for the coefficient. Applying
\eqref{eq:calculation-313} to \(T\) and cancelling these
two phases gives
\[
 \chi_{E_h}(1+T_h)\psi_{E_hK}(-\gamma_h I_Kt)
 =\chi_E(1+T)\psi_{EK}(-\gamma t).
\]
This is the full transported prescription at \(d_K\).
Extensions below this grade do not affect the recursion.

For a change of the recursive label at the same polynomial
use the last-column correction in Step~1 of
Proposition~\ref{calcs:F5.1}. Its basis congruence has relative
precision \(r(m+1)>rm\) over \(K\). Indeed the four valuations
remain distinct modulo four since \(r\) is odd. To see the compatibility of the actual matrix, keep
the same \(t\) for the lifted ratio. Indeed the norm
of \(1+x\), \(v_{EK}x\ge d_K\), agrees with \(1+\Tr x\)
modulo \(\pp_E^a\), since \(2d_K>r(a-1)\).
The ratio kills \(U_E^a\), and
\(z_K/f_K'(z_K)=z/f'(z)\), so trace transitivity gives
precisely the same representing coefficient.
In the common vector space, \(\varpi_K^{a_K}=c\varpi^a\),
\(p_K(cX)=c^2p(X)\) and \(\partial_K=c^{-1}\partial\).
Thus \(b'_K=cb'\), \(\Delta_K=\Delta\otimes 1\) and
\(y'_K=y'\). The two \(H\)-characters agree over each base, the extended groups coincide by the field congruence, and we may read the new field label from the same extended representation. In \eqref{calc:257a} the weight line is unchanged since the coefficient change is invisible on grade \(m\), respectively \(rm\).

To compare the new field labels, denote the changed field
by \(D'\). For \(x'\in (D'K)^\times\) choose \(x\in (DK)^\times\)
by the basis comparison above, so \(x'=(1+R)x\) with
\(R\in\frP_K^{r(m+1)}\). Put
\(1+R_0=(N_{D'K/D'}x')(N_{DK/D}x)^{-1}\),
using multiplication matrices in the common basis.
Order the embeddings of \(K\) over \(F\) and let
\(p_\sigma=\prod_{\tau<\sigma}x^\tau\). Then
\[
 1+R_0=\prod_\sigma
 (1+\operatorname{Ad}(p_\sigma)R^\sigma).
\]
Each \(p_\sigma\) translates the chain and commutes with
\(\beta\). Thus \(R_0\in\frP^{m+1}\) and
\[
 \tr(\beta R_0)\equiv
 \Tr_{K/F}\tr(\beta R)\pmod{\pp_F}.
\]
Indeed products of two errors have grade at least
\(2r(m+1)>2rm\), and both traces lie in \(F\).
The change of field action upstairs is therefore
\(\psi_K(\tr(\beta R))=\psi_F(\tr(\beta R_0))\), precisely
the change at the norms downstairs. This also holds in odd
valuation by \eqref{calc:257a}, since the same weight line
and its normalization are used on the two sides of each
comparison within one field. Consequently the changed label
is the norm pullback on the entire multiplicative group.
Both changes commute with successive lifts by transitivity
of the norm.

\proofstep{3}{Root powers under tame lifting}\hypertarget{proofstep:7031703}{}  For a minimizing test first take its ordinary polynomial by Lemma~\ref{calc:255q}, then its label by the two changes just proved. In \eqref{calc:262a} both unscaled coefficient polynomials are unchanged, and \(2\varpi^{1-a}B_1\) is unchanged since the new \(B_1\) is \(B_1/c\). Thus the identity gives the claimed power. For scalars use \eqref{calc:257b} with the embedded ordinary coefficient, valid for norm lift by linearization, and the power identity for the high scalar root. In Proposition~\ref{calc:255as}, Proposition~\ref{calc:255bc} the exact resultants are unchanged, the principal and ground test actions transfer by Proposition~\ref{prop:tamelabel} and Lemma~\ref{calcs:F5.3}, and the trace phases multiply by \(n\). The quadratic pair square transfers by its arithmetic comparison and Lemma~\ref{calcs:F5.3}; unequal depths exclude a tame summand.

For Lemma~\ref{calc:255aw} the choice of representative remains valid, by the norm computation of \eqref{calc:300e} and the explicit norm comparison below. In detail \(Q(z)\) and \(Q'(z')\) are unchanged under the simultaneous scaling. With \(v=v_EQ,\ l=a-v,\ d'=m-v\), their heights and orders scale by \(r\), and \(l_K=(rm+1)/2-rv\). The intersection quotient on the new \(U^{l_K}\) is the norm lift there, since the companion discrepancy after multiplication by an increment has grade \(l_K+rv=(rm+1)/2\); the second-order term has grade \(rm+1\) and the normed grades round to \(l,a\) as in Lemma~\ref{calcs:F5.3}. Hence the embedded coefficient of the quotient is ordinary from \(\lfloor rd'/2\rfloor+1\), by trace and the higher norm terms. The displayed \(X,M\) in Lemma~\ref{calcs:E4.40} are unchanged and the powers of the scaling uniformizer in the field evaluations are the embedded ground powers. The rank-two pair has no tame constituent by the distinct ordinary truncations, so its square again transfers. Finally all full depths and the contact bounds in these comparisons scale with \(r\); the Euler and unramified factors are handled by the conductor laws. This proves the power assertion for all tests.
\end{proof}

\subsection{Odd Galois lifting and comparison over the enlarged field}

\begin{lemma}[Odd Galois lifting and fixed-mark descent]\label{calcs:F5.3}
Let \(K/F\) be tame Galois of odd degree \(n=rf\),
with ramification index \(r\), residue degree \(f\) and
compatible uniformizers \(\varpi_K^r=\varpi_F\). With trace additive characters, the embedded quadratic labels and the full intersection characters are their norm pullbacks; the corresponding centred roots have the \(rf\)-th power law. The recursive character, changes of mark, and full valuation action are compatible with this lift. If in addition \(n\) is prime to \(|k_F|-1\), invariant
marked presentations in the range of
Lemma~\ref{lem:marked-presentation-descent}(1) descend with
the inverse asserted there, including at \(m=3\).
\end{lemma}
\begin{proof}
We first establish the power law for the arithmetic factors
and the norm law on the intersections. These are the inputs
to Step~3 of Proposition~\ref{calcs:F5.2}. Its first two
steps involve only the compact characters and the quadratic
restriction. We use trace additive
characters along the unramified and totally ramified cyclic steps. The tame different gives conductor ideal \(\pp_K\). More generally, trace lift over a tame extension of ramification index \(r\) carries conductor exponent \(c\) to \(rc-(r-1)\); in particular conductor-one characters retain that normalization after base change of \(K/F\) by the quadratic or quartic field. The odd Galois permutation has trivial determinant. The induction constant is one by pairing each nontrivial character with its inverse at the two odd cyclic steps. Thus \cite[4.6]{DeligneHenniart} applied separately at each positive slope gives the root power used here. It applies to arithmetic representations, to the scalar roots at positive height and to pairs already matched in rank two. It is not a power theorem for a compact quartic.

Every irreducible quadratic test remains irreducible.
Indeed at each cyclic step the constituents of its restriction
have multiplicity one since each constituent extends to its
stabilizer, whose quotient by the subgroup is cyclic. The orbit length divides
both two and the odd step degree. An induction from the
unramified quadratic stays such an induction, with inducing
character pulled back by norm, by Mackey's formula. Its
unramified valuation sign is unchanged since the residue
degree is odd. For a scalar translate the scalar character
also pulls back by norm. These arguments do not require
inverting the degree on the residue character group.

For the odd quadratic input, Proposition~\ref{prop:tamelabel} gives the embedded coefficient \(\gamma\) and the full label \(\chi_E\circ N_{EK/E}\). The permutation determinant is trivial for an odd Galois extension, so there is no additional sign. In particular the principal and central actions are the norm pullbacks and the value at \(\gamma\) is \(\chi_E(\gamma)^n\). Since \(v_{EK}\gamma=-rm\) is odd and central valuations are even, this also fixes the full valuation action. This input uses only the proved rank-two standard correspondence.

\proofstep{1}{Norm transport of intersection characters}\hypertarget{proofstep:7036208}{}  In \eqref{calc:270a}, Lemma~\ref{calc:255aw} take \(v<a\), \(l=a-v\), \(d'=m-v\). We use the same \(Q\) after the affine scaling, since \(c^2\varpi=\varpi_K\). The displacement order is \(rv\), so the distance above
\(rm\) is \(rd'=r(m-v)\). Here \(l_K=a_K-rv>0\) and
\(\lceil l_K/r\rceil=l\). The quotient character on \(U_{EK}^{l_K}\) is invariant. Indeed the field pair, both companion actions in the unscaled bases, the true labels, and the matrix trace law are invariant. On a ground unit in \(U_E^l\), factor the two multipliers as in \eqref{calc:270a}. The principal correction matrix has grade at least \(a\), so its scalar extension has grade \(\ge ra\ge a_K\). Thus the matrix trace and the two field evaluations give the \(n\)-th power of the ground quotient. For any \(x\in U_{EK}^{l_K}\) its norm belongs to \(U_E^l\). The quotient of the new character by the norm pullback, evaluated at \(x\) and raised to \(n\), is its value at that norm, hence one. Odd powering is injective on principal characters. This proves the assertion on the entire intersection with no choice of extension. The coefficient \(-Q/(\varpi^{a-1}z)\) is unchanged since \(\varpi_K^{a_K-1}z_K=\varpi^{a-1}z\), and is ordinary above \(rd'/2\) by the trace and the higher norm terms. In \eqref{calc:270b} one may therefore take the norm lift for the whole extension. In Lemma~\ref{calcs:E4.40} the embedded \(X,M,Q'\) and the same true field labels give the desired power. The squared quadratic denominator has no tame summand since a common wild constituent would give a tame twist and thus identical ordinary truncations. The rank-two signed calculation suffices here.

\proofstep{2}{Recursive grade and change of mark}\hypertarget{proofstep:7037863}{}  By Steps~1 and~2 of Proposition~\ref{calcs:F5.2}, the
recursion holds at \(j_K=(ru+1)/2\) and both changes
of presentation preserve the full norm label. In particular,
the comparison of the two actions on the same weight line
in each field includes the odd valuations in \eqref{calc:257a}.
In \eqref{calc:262a} the identities \(B_{1,K}=B_1/c\) and
\(\varpi_K^{1-a_K}=c\varpi^{1-a}\) preserve the signed
phase. The two terms of \eqref{calc:257b} transfer by the
full label and the positive-height scalar power in the second
formula. This proves the forward assertions even when the degree
has a common factor with \(|k_F|-1\). In particular these
assertions apply to the towers of ramification \(7^j\)
and \(31^l\).

For the inverse on invariant upper presentations, now assume
\(\gcd(n,|k_F|-1)=1\) and apply
Lemma~\ref{lem:marked-presentation-descent}(1) with the lift
of Proposition~\ref{calcs:F5.2}.
\end{proof}

\begin{proposition}[The high response of an even quartic type]\label{calcs:F5.4}\label{calc:255tc}
In the family of Lemma~\ref{calcs:E1.7}, including \(u<m\), put \(d=m/2,\ \omega=\omega_\Pi\). For a genuine scalar or quadratic tensor input \(S\) of depth \(t>3d/2\) take its signed coefficient \(G\), including any scalar shift, and put \(q=\tr(G^{-1})\). Then
\begin{equation}\label{eq:calculation-314}
\fitmath{.86\linewidth}{{\frac{w(\Pi\times S)}{w(S)^3 w(\omega S)}
                     =\psi_F\big(e_2(\beta)\,q\big).}}
\end{equation}
Thus with the centre fixed, a single scalar height \(\lfloor3d/2\rfloor+1\), with all ordinary coefficients, suffices to compare all higher tests to the arithmetic side by Lemma~\ref{calcs:D1.4}. This does not require any arithmetic induction hypothesis.
\end{proposition}
\begin{proof}
Here is a verification keeping the test character on its nonordinary grades. Write \(s=\dim S\), \(N=\det G\), \(\Lambda_S\) for its ordinary field label including the action of any scalar twist. For a line \(\eta\) of height at most \(d\) with coefficient \(A\), \(v_FA\ge-d\), ordinary on \(U_F^{>d/2}\), one has
\begin{equation}\label{eq:calculation-315}
\fitmath{.86\linewidth}{\frac{w(\eta S)}{w(S)}
    =\psi_F(sA)\,\eta(\det(G+A))^{-1}\Lambda_S(1+A/G)^{-1}.}
\end{equation}
The translation formula \eqref{eq:calculation-315} uses only
\(t>d\). It is the standard quotient proved at the start
of the proof of Lemma~\ref{calcs:D1.2}, with
\(C=G,\ S=A,\ \vartheta=\Lambda_S,\ \omega=\eta\)
in the notation there. Only the calculation before introducing
the quartic integral is needed. In rank one use the
translated Tate integrals. In rank two one can see the common
cancellation for both periods by the following additive coset test, on the period-two chain in the ramified chart or period one in the unramified chart. For period \(p\) put \(k=\lfloor pt/2\rfloor+1\). On grade \(k\) the extra determinant law is the trace at \(A\), and the two ordinary coefficients are \(G,G+A\). Both shift by \(-pt\). The dual cosets have the respective forms \((G+A)(1+X),G(1+X)\), with \(X\) of grade at least \(pt+1-k\). On this grade too \(\eta(\det(1+X))=\psi_F(A\tr X)\), since \((pt+1-k)/p\ge t/2>d/2\) and the second minor lies beyond \(d\). This cancels exactly the variable Fourier change. The constant change in the character of the type vector is the principal field action at \(1+A/G\), giving \eqref{eq:calculation-315} also when a middle integral remains. The ordinary coset character for a scalar-leading test follows by the determinant expansion at grade \(k\); for a depth-zero core plus scalar take a regular integral
generator in the unramified field. Adding this generator
to the scalar coefficient does not change the trace on
grade \(k\), or the principal action in the quotient.
Indeed at \(1+A/G\) this replacement changes the argument
by a unit of depth at least \(2t-d>t\), and in
\(\det(G+A)\) the relative change has depth at least
\(t>d\).

For a low coefficient \(\alpha=\beta,\gamma\) write \(A=\Tr\alpha,\ B=e_2(\alpha)\), \(\lambda_\alpha=\lambda_D,\chi_E\) respectively, \(\eta=\lambda_\alpha|_{F^\times}\). Then \(A\) is ordinary for \(\eta\) on the required grades by the ordinary matrix laws above grade \(m\) in rank four and from \(a\) in rank two. Define
\begin{equation*}
\fitmath{.987\linewidth}{R_\alpha=\psi_F(sA)\,
     \lambda_\alpha(\det(G+\alpha))^{-1}
     \Lambda_S\big(\det(1+\alpha/G)\big)^{-1},}
\end{equation*}
where the first determinant takes the test conjugates, the second the source conjugates. Divide by \eqref{eq:calculation-315}. In the first label after removal of \(N\) the remaining argument is \(1+q\alpha\) plus order at least \(2(t-d)\) in ground units. It is ordinary since \(t-d>d/2\), and the quadratic term after pairing is killed since \(2t>3d\). The same applies to \(A\). Their contribution to the quotient is
\(\psi_F(q(A^2-\Tr\alpha^2))=\psi_F(2Bq)\).
For the test label take the quotient of arguments before linearizing. It is \(1+B/G^2\) modulo order \(3(t-d)>t\). Its increment has order \(\ge2(t-d)>t/2\), so it contributes \(\psi_F(-Bq)\). This proves
\begin{equation}\label{eq:calculation-316}
\fitmath{.86\linewidth}{R_\alpha=\frac{w(\eta S)}{w(S)}\psi_F(Bq).}
\end{equation}
For \(m=1\) one can conclude directly from the ground
compact calculation in Step~1 of Proposition~\ref{calcs:F5.11}.
It gives \(w(S)^4\) at trivial centre, since \(t>3/4\) implies
\(t\ge1\). In the normal form \(e_2(\beta)=-2c_0\) is integral
and \(q=\tr(G^{-1})\) has positive order. In fact for any
representative the four conjugates \(\beta_i\) have the same
nonzero reduction of \(\varpi\beta_i^2\), since the parameter
field is totally ramified. The six products
\(\varpi\beta_i\beta_j\), \(i<j\), therefore have the same
reduction by injectivity of squaring in residue characteristic two.
Their sum reduces to zero, so \(e_2(\beta)\in\OO_F\). A tame or unramified
twist \(\mu\) of the source replaces \(w(S)^4\) by
\(w(\mu S)^4=w(S)^3w(\mu^4 S)\), by \eqref{eq:calculation-315}
at \(A=0\). This gives the formula for every centre. Only the
ground calculation is used here. The application of the present
proposition in that descent is over the larger field at \(m>1\).

Suppose now \(m>1\). For a scalar, \eqref{calc:257b}
identifies \(R_\beta\) with \(w(\Pi S)/w(S)^4\).
The field argument has even valuation, so the two notations
\(\lambda_{\rm ev}\) and \(\lambda_D\) give the same value.
For a quadratic input Proposition~\ref{calcs:E4.46} gives
\[
 \frac{w(\Pi\times S)}{w(\tau_0\times S)^2}
             =\frac{R_\beta}{R_\gamma^2}.
\]
Here the test label is evaluated on the quotient of the two
principal arguments, and the additive term is
\(\psi_F(2\Tr\beta-4\Tr\gamma)\).

To identify the remaining rank-two factor put
\(h_*=\lfloor3d/2\rfloor+1\).
For a scalar \(S\) of height \(h_*\), the rank-two standard
integral in the proof of Lemma~\ref{calcs:D1.2} gives
\(w(\tau_0 S)/w(S)^2=R_\gamma\). Thus by
\eqref{eq:calculation-316} the scalar profile of the rank-two
parameter has coefficient \(N_{E/F}\gamma\) modulo
\(\pp_F^{1-h_*}\). Indeed every \(G\) of order \(-h_*\)
occurs by extending the ordinary character on
\(U_F^{\lfloor h_*/2\rfloor+1}\), and the reciprocals generate
\(\pp_F^{h_*}\) additively. The annihilator assertion uses
conductor ideal \(\pp_F\).
The proof of Lemma~\ref{calcs:D1.4} treats
\(W(Z)=Z-(\dim Z-1)-\det Z\) also in rank two.
Apply it to the parameter of \(\tau_0\). For every \(t>3d/2\) one has
\(v_F q\ge\lceil t\rceil\ge h_*\), so the precision just
obtained suffices. Changing the ordinary matrix representative
by order at least \(-t/2\) changes the reciprocal by order at
least \(3t/2>2d\). The signed rank-two comparison and
\eqref{eq:calculation-316} now give
\(w(\tau_0\times S)/w(S)^2=R_\gamma\) for the quadratic input.
Substitution proves \eqref{eq:calculation-314} with the positive
sign. The Euler factors are one and the depths give the
corresponding conductor powers.

Finally, for any irreducible quartic parameter \(Y\) of the same
depth and determinant, individual agreement at the scalar height
\(h_*\) is equivalent by the same annihilator calculation to
\[
                  A_Y-e_2(\beta)\in\pp_F^{1-h_*}.
\]
This condition gives every scalar and quadratic comparison for
\(t>3d/2\) by Lemma~\ref{calcs:D1.4}, also for \(m=1\).
\end{proof}

\begin{proposition}[Two-sided bounded comparison over highly ramified fields]\label{calcs:F5.5}\label{calc:255td}
For every odd \(m\ge1\) and every dyadic \(F\) with \(e_F>m/2\), the even family of Lemma~\ref{calcs:E1.7} has a two-sided local correspondence at the minimum, preserving the centre and all signed scalar and quadratic tests of depths \(<e_F\). It is determined already in the arithmetic-to-compact direction by the centre, low scalar standards through \(\lfloor m/2\rfloor\) and the signed minimizing set. If \(e_F>3m/4\) every signed factor and the inverse hold, including on the full scalar saturations. This includes \(u=m\), all compact second coefficients, both kinds of minimizing quadratic test, and requires no quartic induction criterion.
\end{proposition}
\begin{proof}
We first show that the indicated bounded data separate the
compact classes. The signed minimizing set specifies the value
\(2m+u\) of the minimum, even if only central values are recorded:
vary a minimizing test by unramified characters and use
\eqref{eq:short-power}. For \(u\ge m>1\) apply
Proposition~\ref{calcs:F5.1}.

Suppose \(u<m\). Fix an ordinary presentation of one common
minimizer and write \(\rho\) for the relative quadratic
representation in \eqref{calc:269b}. By \eqref{calc:258a}
the centre determines \(\omega_\rho\) on \(F^\times\), and
the low standards determine its values on \(\gamma+C\) for
\(v_F C\ge-\lfloor m/2\rfloor\). Indeed every nonintegral
coefficient in this range occurs by extension of its ordinary
unit character. The untwisted value gives \(\omega_\rho(\gamma)\).
For integral \(C\) the value is unchanged, since \(1+C/\gamma\)
lies in \(U_E^m\) and \(\rho\) has Swan \(u<m\).
As \(v_E\gamma=-m\) is odd, every unit of \(E\) is a ground
unit times \(1+C/\gamma\) in this range: expand it in the basis
\(1,\gamma^{-1}\) and compare the two valuation parities.
Together with \(\gamma\) and \(F^\times\) these units generate
\(E^\times\). Thus the two relative centres agree. The minimizing
values in \eqref{calc:263a} now give the same scalar factors of
\(\rho\) for every character of height \(<(u+1)/2\).
Proposition~\ref{calcs:E2.8} recovers \(\rho\) and hence the
compact class.

It remains to separate the classes at \(m=1\).
Normalize the common centre to one by a common tame and unramified
twist, transporting the tests by the inverse twist.
Use the compact normal form of Propositions~\ref{calcs:F5.9}
and~\ref{calcs:F5.10} below. The minimizing leading square
determines \(b\). Fix its lift \(c_0\) of valuation \(-1\)
as there. Take the matched test of trivial centre and
standard root \(-1\). Its pair value \(-C\) determines \(C\).
To recover \(A\) we need only the tame twists of this same test.
Indeed the direct determinant is in \(U_F^1\) and the dual
determinant is in \(\det(U^{-1})U_F^1\), with
\(U=k_0G_0\) and \(\det U=-k_0^2c_0\).
These are the two support calculations in
Proposition~\ref{calcs:F5.9}. Twisting the test in the
tensor convention by \(\eta\circ\det\), with \(\eta\) a residue
character trivial on \(\varpi\), multiplies the dual integrand
by \(\eta(\det U^{-1})\) and leaves the direct one unchanged.
The functional-equation sign is unchanged since
\(\eta(-1)=1\). Hence the inverse ratios at the mark determine
\[
 \overline{-\varpi^3\det U}=A^2 b.
\]
Squaring is bijective on \(k_F^\times\), also when \(|k_F|=2\).
This recovers \(A\) without using a nonminimizing test.
The compact classes agree by the normal form and the action
of the four unramified normalizations on \(C\).

For existence and the inverse use Proposition~\ref{calcs:F5.12}
below, which is independent of this bounded comparison.
Use its step~(3) for \(m=3\) and
Proposition~\ref{calcs:F5.11} for \(m=1\).
Restrict the resulting identities to the stated depth range. The separation just proved identifies
the compact image using only the bounded data. Transfer of scalar
twists to the tests gives the assertion on the full orbits.
\end{proof}

\subsection{The scalar stationary formula and specialization}

\begin{lemma}[The scalar stationary formula for the signed source list]\label{calcs:F5.6}\label{calc:255tx}
Put \(Z=Y_F-2T-\eta+1\) , and use the signed list of sources
\((\beta,\lambda_D)-2(\gamma,\chi_E)-(A,\eta)+(0,1),\)
where \(A\) is an ordinary coefficient of \(\eta\) of order \(\ge-d\) on grades \(>d/2\). We use \(\prod_\alpha,\sum_\alpha\) with the indicated multiplicities and the trace and norm over each source field. For a high \(\xi\) with ordinary coefficient \(C\), the compact expression to compare with \(w_F(Z\xi)\) is
\begin{equation*}
\fitmath{.86\linewidth}{B(\xi)=\psi_F\!\left(\sum_\alpha\Tr\alpha\right)
       \prod_\alpha\lambda_\alpha(1+\alpha/C)^{-1}
       \xi\left(\prod_\alpha N(1+\alpha/C)\right)^{-1}.}
\end{equation*}
\end{lemma}
\begin{proof}
Here \(Y_F\) denotes the proposed ground parameter for \(\Pi\), \(T\) the parameter of the mark \(\tau\), and
\(\eta=\omega_\Pi/\omega_\tau^2\), equal to \(\det Y_F/(\det T)^2\) under the determinant comparison. We take \(\Sw\xi>d=m/2\). The ordinary laws of the two types on scalar increments of order \(>d/2\) give the stated bound for a coefficient of \(\eta\). Apply the high branch of \eqref{calc:257b} to the quartic and the same standard quotient in ranks two and one, retaining the middle shell as in \eqref{eq:calculation-315}. In each rank the high line contributes its root to the power of that rank. The signed sum of ranks is zero, and the common argument \(C\) in the field labels contributes
\(\omega_\Pi(C)^{-1}\omega_\tau(C)^2\eta(C)=1\).
The remaining field arguments are \(1+\alpha/C\), giving the asserted phase and inverse norm argument. The same cancellation works with trace characters and normed labels in unramified extensions.
\end{proof}

\begin{lemma}[Propagation of high scalar agreement]\label{calcs:F5.7-78585-0}\label{calc:255tm}
The conclusion of Lemma~\ref{calc:255tj} at a single height \(b>e_F\), if valid for every line there over arbitrarily large odd unramified extensions prime to any fixed auxiliary integer, holds for every line of every height \(h>b\) over \(F\). Keep its hypotheses on \(Z\).
\end{lemma}
\begin{proof}
The point is to express the relative root at a variable reciprocal linearizer using a fixed additive lattice, even though the actual stationary shell changes at specialization.

Write a desired line on principal units as
\begin{equation*}
\fitmath{.987\linewidth}{\chi_*(x)=\chi_0(x)\psi_F(y_*^{-1}\log x),
                    \quad v_F y_*=h,\quad \Sw\chi_0<b .}
\end{equation*}
This is possible because logarithm identifies \(U^b\) with \(\pp^b\) for \(b>e_F\), preserving each subsequent grade. Vary \(y=y_*+\varpi^b[z]\) over the residue fields of Lemma~\ref{calcs:F1.7}, keeping the fixed line by norm lift and using the trace additive character. Use the same extension convention on residue lifts and the uniformizer. An unramified change has no effect by virtual dimension and conductor zero. For a tame change \(\nu\), apply \cite[4.9]{DeligneHenniart} to the two dimension-zero factors \(Z,\nu-1\) against the high line. Their break bounds sum to strictly less than \(b\). All nonzero \(z\) give height \(b\).

We use the same dimension-zero inductions as in Lemma~\ref{calcs:F1.7}. For each field \(M\), write \(r=e(M/F), w\) for the wild different, \(\psi_M\) for the raw character of conductor exponent \(1-w\), and put
\begin{equation*}
\fitmath{.987\linewidth}{B=rb-w,\quad K=\lceil B/2\rceil,\qquad
   H=r v_F(y)-w\ \ge B .}
\end{equation*}
For \(y\) over the unramified extensions use the corresponding valuations. The varying pullback \(\rho\) has height \(H\) and the fixed low \(\theta\) has height \(D<B\). Take its raw ordinary coefficient \(l\) on grade \(K\). Denote an actual ordinary coefficient of \(\rho\) by \(c_*\), so \(d_*=yc_*\) has leading residue one. This follows from the top norm trace above the last break, as in Lemma~\ref{calcs:F1.7}.

\proofstep{1}{Precision of the combined Tate quotient}\hypertarget{proofstep:7049069}{}  In \eqref{eq:calculation-151} one may use \(c=d/y\) for any \(d\equiv d_*\bmod\pp_M^K\). Indeed put \(v=c-c_*\). The quotient of the proposed expression by the true one is
\begin{equation*}
\fitmath{.987\linewidth}{\theta\left(1+\frac v{c_*+l}\right)^{-1}
 \rho\left(1-\frac{lv}{(c_*+l)(c_*+v)}\right)^{-1}.}
\end{equation*}
The two increments start at \(K\) and \(K+H-D>H/2\). Their ordinary phases combine to
\begin{equation*}
\fitmath{.987\linewidth}{\psi_M\left(\frac{-lv^2}{(c_*+l)(c_*+v)}\right)=1}
\end{equation*}
by \(2K>D\). This is essential at the exceptional, deeper height. It would not be legitimate to use a shortened linearizer in the separate Tate factors.

\proofstep{2}{Polynomial dependence on the reciprocal}\hypertarget{proofstep:7049798}{}  Determine \(d\bmod\pp_M^K\) by the single law on \(X\in\pp_M^{1-w-K}\)
\begin{equation}\label{eq:calculation-318}
\fitmath{.86\linewidth}{\psi_M(d X)=
     \chi_{0,M}(1+yX)\,
     \psi_M\left(\frac{\log(1+yX)}{y}\right).}
\end{equation}
Here and below use unramified norm and trace on extension. This is the ordinary law since \(v_M(yX)\ge H+1-K>H/2\); trace duality gives exactly the indicated precision. Unlike a formula for \(c_*\), \eqref{eq:calculation-318} has no negative power of \(y\) after expanding the logarithm. The expansion converges uniformly on this fixed lattice since \(B+1-K>0\).

For completeness evaluate \eqref{eq:calculation-318} on \(X_i[x]\) for an unramified integral basis of the lattice as in Lemma~\ref{calcs:F1.7}. Its additive expression to fixed precision is a polynomial in \([z],[x]\) with fixed coefficients: for the \(\chi_{0,M}\)-factor use the truncated-series formal logarithm of Lemma~\ref{calcs:F1.7} on the principal unit \(1+yX_i[x]\). The coefficient of its increment is divisible by the uniformizer coefficientwise, so the formal argument applies. The same Teichm\"uller orthogonality in \(x\) selects just the powers \(2^j\), now with polynomial coefficients in \([z]\). Applying inverse Frobenius and the fixed trace-dual basis produces a representative of \(d\) polynomial in \([z^{1/2^j}]\) to the required precision. It is one modulo the maximal ideal coefficientwise: combine equal powers and reduce the lowest digit, using arbitrarily large residue extensions. Inversion therefore uses finite geometric expansions. The assertion includes \(z=0\) by the very same additive law.

In the product of \eqref{eq:calculation-151}, cancel the common factor \(1/y\) by the determinant, leaving \(\theta(d+yl)\) on principal units. The fixed character part of \(\rho\) is at \(1+yl/d\), also principal. The only apparent pole in the additive exponent is
\(y^{-1}\log(1+yl/d)=l/d-y(l/d)^2/2+\cdots .\)
This converges uniformly since \(v_M(yl)\ge B-D>0\), and can be truncated uniformly to any required precision. The formal-character argument again applies to the two principal-unit factors. It follows that the relative root is an additive trace phase of a polynomial in the indicated nonnegative powers, including its constant at \(z=0\). By hypothesis it is one for all \(z\ne0\). We apply Lemma~\ref{calc:255ok}, or sum the polynomial on the nonzero Teichm\"uller units after a Frobenius substitution. The value at zero is the unramified \(n\)-th power of the desired ground root and is two-primary, so the odd power removes no sign. This proves propagation.
\end{proof}

\begin{lemma}[Specialization of an additive phase]\label{calcs:F5.7-69721-0}\label{calc:255ok}
Let \(F_d/F\) be unramified of degree \(d\), with residue field \(k_d\). Write \([z]\) for a Teichm\"uller lift. We use \(\psi_{F_d}=\psi_F\circ\Tr_{F_d/F}\). Consider phases \(B_d(z)\) which are products of the following factors, given by fixed expressions independent of \(d\).

\noindent\(\bullet\)\enspace A constant \(\epsilon^d\) with \(\epsilon\) a root of unity of order a power of two.

\noindent\(\bullet\)\enspace An absolute residue trace sign on a polynomial in \(z^{1/2^j}\) with coefficients in \(k_F\).

\noindent\(\bullet\)\enspace An additive character \(\psi_{F_d}(A_d(z))\) where the argument has a uniform lower valuation bound and its finitely many uniformizer digits through order zero are polynomials of this same kind.

If \(B_d(z)=1\) for all nonzero \(z\in k_d\) for arbitrarily large odd \(d\), then \(B_1(0)=1\).
\end{lemma}
\begin{proof}
\proofstep{1}{Polynomial approximation after Frobenius substitution}\hypertarget{proofstep:7053470}{}  A fixed Frobenius substitution permutes nonzero inputs and clears inverse powers. After possibly a further such substitution each additive argument agrees modulo the character kernel with a polynomial in \([z]\) of bounded degree over \(F\). Indeed for a digit polynomial \(P\), lift its coefficients arbitrarily to an integral polynomial \(\widetilde P\). Then \(\widetilde P([z])^{2^j}\) agrees with \([P(z^{2^j})]\) to arbitrarily prescribed fixed precision for sufficiently large \(j\), provided the coefficients are in the prime field. In general use lifts of the inverse Frobenius images of the coefficients under \(2^j\). This follows by successively squaring two integral elements congruent modulo the maximal ideal, one of which is the Teichm\"uller lift. The bounds are independent of the residue extension.

Choose an odd \(d\) as in the hypothesis with \(|k_d|-1\) larger than every resulting degree. Sum each polynomial over the nonzero Teichm\"uller roots. Only its constant term survives, multiplied by \(|k_d|-1\). The same power-sum identity holds for the residue polynomials. Consequently
\begin{equation*}
\fitmath{.987\linewidth}{1=\prod_{z\in k_d^\times}B_d(z)
        =B_1(0)^{d(|k_d|-1)} .}
\end{equation*}
The exponent is odd and the order of the base phase is a power of two. This proves the assertion.

\proofstep{2}{Criterion for polynomial digit dependence}\hypertarget{proofstep:7054815}{}  It suffices to perform a bounded number of additions and multiplications, division by elements of fixed valuation and fixed nonzero leading residue, extraction of specified digits, and residue Frobenius and its inverse. Indeed the same polynomial approximation after a common Frobenius substitution handles sums and products of Teichm\"uller digits. To extract digits of an integral polynomial in \([z]\), reduce the leading coefficient function and subtract its Teichm\"uller lift before dividing by the uniformizer. After the substitution and approximation, the difference has all coefficients divisible by the uniformizer, since its reduction vanishes identically over the algebraic closure. Repeat through the required precision. Unit inversion uses a finite geometric series after removing the fixed leading coefficient. Division by fixed powers only shifts digits. This argument also works with Laurent inputs of bounded negative order and exact cancellations before digit extraction. In particular it does not replace mixed-characteristic addition by residue addition across a carry.

\proofstep{3}{Polynomial digits for Hilbert symbols}\hypertarget{proofstep:7055933}{}  The same criterion covers quadratic Hilbert symbols in a fixed dyadic local field \(K\) under unramified extension, for inputs of fixed valuation and fixed nonzero leading residue with polynomial digits as above. Write \(\pi\) for its uniformizer and \(e=v_K2\). Teichm\"uller units are squares. Expand a principal unit into factors \(1+[u_j]\pi^j\) through \(2e\) by successively removing the first allowed digit, including zero. All operations have unit denominators with leading residue 1. Deeper units are squares by Hensel. For \(x=[u]\pi^j\), \(y\) of positive order, Steinberg gives
\begin{equation*}
\fitmath{.987\linewidth}{(1+x,1+y)=\left(1+\frac{xy}{1+x},-\pi^j(1+y)\right).}
\end{equation*}
Indeed apply it to \(1+x(1+y)\) and \(1+x\); for \(u=0\) both sides are 1. This strictly raises the depth of the principal first entry. Separate the powers of \(\pi\) in the second entry, noting that \(-1\) is principal. For \((1+x,\pi)\) and odd \(j\) replace \(\pi\) by \(-1\) using Steinberg, then use the same increase. For even \(j<2e\), divide the first entry by \((1+[\sqrt u]\pi^{j/2})^2\), raising its depth to at least \(e+j/2\). At depth \(2e\), \((1+4w,\pi)\) is the absolute trace sign of \(\bar w\), by reduction of \(X^2-X-w\) and the unramified norm rule. Finally \((\pi,\pi)=(\pi,-1)\). This gives a bounded recursion without testing for a first nonzero variable digit. It applies to the fixed totally ramified fields used below since their residue fields are unchanged.
\end{proof}

\subsection{Transfer of scalar factors}

\begin{lemma}[The stationary formula for high quadratic factors]\label{calcs:F5.7}\label{calc:255ty}
Keep \(b=2e>d\), \(u\ge m\), and the signed source list of Lemma~\ref{calc:255tx}. For every quadratic input of full depth \(t\ge b\), including a split input of two equal depths, the compact quotient has the stationary expression displayed below. For an induced test its final three factors have the exact principal-character evaluation given there, with the ground quadratic-character correction in the trace coefficient. The formula remains valid when the two split coefficients coincide and is uniform under unramified extension.
\end{lemma}
\begin{proof}
Keep \(b=2e>d,\ u\ge m\), the signed list and \(Z\) of Lemma~\ref{calc:255tx}. Take a quadratic input \(S\) of full depth \(t\ge b\), allowing a split input of two equal depths. Write \(G\) for an actual coefficient, \(\Lambda\) for its compact label on principal units, and \(\omega=\det S\). For a split input use the two ordinary coefficients and product label. Write
\begin{equation*}
\fitmath{.987\linewidth}{F(X)=X^2+pX+n=\det(G+X),\qquad
 R(z)=\prod_\alpha N(1+z\alpha).}
\end{equation*}
In the formal quadratic order \(z^2=(p/n)z-1/n\) write
\(R(z)=a(1+\ell z).\)
Assign \(z\) weight \(t\). Then \(\ord(a-1)\ge2(t-d)\), \(\ord\ell\ge-d\); moreover \(a-1\) is divisible by \(1/n\) in the convergent expansion in \(p/n,1/n\). We use the formal order even if the two coefficients coincide. By Proposition~\ref{calc:255bc}, \eqref{eq:calculation-315} the compact expression to compare with \(w_F(ZS)\) is
\begin{equation}\label{eq:calculation-319}
\fitmath{.86\linewidth}{\begin{aligned}
 B_S&=\psi_F\big(2\textstyle\sum_\alpha\Tr\alpha\big)
    \prod_\alpha\lambda_\alpha(F(\alpha))^{-1}
       \,\omega(a)^{-1}
         \frac{w_F(S\mu)}{w_F(S)}\mu(F(\ell))\psi_F(-2\ell),       
 \end{aligned}}
\end{equation}
where \(\mu\) is any line of height \(\le\lfloor d\rfloor\) with coefficient \(\ell\) on grades \(>d/2\). Indeed the last three factors are \(\Lambda(1+\ell/G)^{-1}\). The same formula for the split case follows by multiplying the scalar expressions. Cancellation of \(\prod\lambda_\alpha(n)\) is understood.

\proofstep{1}{Precision of the quadratic}\hypertarget{proofstep:7059691}{}  In \eqref{eq:calculation-319} either coefficient of \(F\) may be changed with gain \(k>d/2\) from its assigned weight \(-t,-2t\), respectively, recomputing \(a,\ell,\mu\) with the changed polynomial. No change is made in the arithmetic \(S\). To prove this write \(D(X)=\Delta p X+\Delta n\). The first label changes contribute the additive phase of
\begin{equation*}
\fitmath{.987\linewidth}{-\sum_\alpha\Tr
                                  \alpha D(\alpha)/F(\alpha).}
\end{equation*}
At the new \(\ell'\) use \eqref{eq:calculation-315} with the original matrix and the new \(\mu'\). The leftover \(\mu'\)-factor contributes \(\ell D(\ell)/F(\ell)\) by the ordinary law. The two changes in \(a,\ell\) contribute
\begin{equation*}
\fitmath{.987\linewidth}{-\Tr_{G}\,G
                      \left(\Delta a/a+\Delta\ell/(G+\ell)\right).}
\end{equation*}
Here the trace means sum over the two formal roots with multiplicities. Indeed \(\Delta\ell\) has order \(\ge k-d\), \(\Delta a\) order \(\ge 2(t-d)+k\); both ratios to be paired against \(G\) have order at least \(t-d+k>t/2\). All second variations in these phases are killed by \(2k>d\), since every nonconstant term before multiplication by \(G\) already has gain \(t-d\). The first-order sum vanishes identically. Differentiate \(R(1/G)=a(1+\ell/G)\) along a moving root \(G\), and use
\(\sum_G dG/(G+x)=D(x)/F(x)\) at fixed \(x\). This gives
\begin{equation*}
\fitmath{.987\linewidth}{\sum_G G(da/a+d\ell/(G+\ell))
   =-\sum_\alpha\Tr\alpha D(\alpha)/F(\alpha)
                           +\ell D(\ell)/F(\ell).}
\end{equation*}
The identity of symmetric coefficients extends to coincident roots by the formal quadratic reduction. This proof does not differentiate roots in a valuation estimate.

\proofstep{2}{Expression on a ramified inducing field}\hypertarget{proofstep:7061541}{}  Suppose \(S=\Ind_{P/F}\xi\) with ramified quadratic \(P/F\) of break \(i\le b\), \(\Sw\xi=H=2t-i\) by induction. Put
\(B=2b-i\ge e_P,\qquad K=\lceil B/2\rceil .\)
Only the precision calculation of Step~1 in the propagation lemma is needed, which uses \(H\ge B>D\) for the low height bound \(D\) below and does not require strict inequality with \(e_P\).
We use the raw trace additive character on \(P\) of conductor exponent \(1-i\). Let \(C\) be a true raw ordinary coefficient of \(\xi\), or any one agreeing with it to relative precision \(K\). Write \(\kappa_P\) here for the quadratic character of \(P/F\) on the ground, \(p_0\) for its coefficient on grades \(>b/2\). In \eqref{eq:calculation-319} we may use
\begin{equation}\label{eq:calculation-320}
\fitmath{.86\linewidth}{n=N_{P/F}C,\qquad p=\Tr_{P/F}C+p_0 .}
\end{equation}
For a true coefficient the trace assertion to the required precision follows from \(\omega=\kappa_P\,\xi|_{F^\times}\) on grades \(>t/2\), since doubled grades there exceed \(H/2\). For the norm use every line of height \(l<t/2\).
The quotient of the twisted standard by the original one
is the inverse value of the line at \(n\). Indeed on the
two cosets in the proof of \eqref{eq:calculation-315}
the determinant increments have order at least
\(\lceil t/2\rceil>l\), so one uses zero translation here
even if \(l>d\). Induction gives the inverse value at \(N C\),
since the norm pullback has height \(\le\max(l,2l-i)<H/2\). Indeed \(l<t/2\le H/2\) even at \(t=i\), and \(2l-i<t-i\le H/2\). This yields the required relative precision \(\lceil t/2\rceil>d/2\). For the shortened coefficient write \(C'=C(1+x)\),
\(v_P x\ge K\). We have \(v_PC=-2t\). The different
exponent \(i+1\) gives
\[
 \begin{aligned}
 v_F\bigl(N(C')/N(C)-1\bigr)
   &\ge\min\{K,\lceil(K+i)/2\rceil\},\\
 v_F(\Tr_{P/F}(C'-C))+t
   &\ge\lfloor(K-2t+i+1)/2\rfloor+t
    \ \ge (K+i)/2 .
 \end{aligned}
\]
Indeed the first increment is \(\Tr_{P/F}x+N_{P/F}x\).
In the trace bound we round before adding \(t\), which
may be a strict half-integer. Since \(K\ge b/2\) and
\(K+i\ge b\), both gains exceed \(d/2\).
Step~(1) proves \eqref{eq:calculation-320} also with \(C'\).

Take \(L_\ell\) an ordinary raw multiplier on grade \(K\) of \(\mu\circ N_{P/F}\). It is specified there by
\begin{equation*}
\fitmath{.987\linewidth}{\psi_P(L_\ell x)=\psi_F\big(\ell(N_{P/F}(1+x)-1)\big);}
\end{equation*}
the norm increment has order at least \(\min(K,\lceil(K+i)/2\rceil)>d/2\). The height bound \(D=\max(\lfloor d\rfloor,2\lfloor d\rfloor-i)<B\) permits \(v_P L_\ell\ge-i-D\). We use \eqref{eq:calculation-151} over \(P\) and the shortening in Lemma~\ref{calc:255tm}. The last three factors of \eqref{eq:calculation-319} become
\begin{equation*}
\fitmath{.86\linewidth}{{\displaystyle
 \psi_P(L_\ell)\,\xi(1+L_\ell/C)^{-1}
       \psi_F\left(\ell\left(\frac{F(\ell)}{N(C+L_\ell)}-1\right)-2\ell\right).
 }}
\end{equation*}
Indeed before linearization there is a \(\mu\)-value on the displayed quotient. Every change of \(\mu\) by a character of height \(\le\lfloor d/2\rfloor\) leaves its prescribed coefficient and \(L_\ell\) valid. The value \eqref{eq:calculation-319} is unchanged by the proved precision rule. Hence the quotient belongs to \(U_F^{\lfloor d/2\rfloor+1}\), proving the linearization, including for the shortened \(C\). This avoids assuming that the norm of a scalar multiplier is its raw midpoint after wild restriction.

For unramified quadratic induction use \(H=t,\ B=b,\ K=b/2,\ D=\lfloor d\rfloor\), with raw conductor exponent one and \(p_0=0\). The norm preserves the unit filtration and is onto at each grade, so the low line pulls back with unchanged height. The determinant on grades \(>t/2\) prescribes the trace there, and the same low twists of heights \(<t/2\) prescribe the norm to relative precision \(\lceil t/2\rceil\). Shortening the coefficient now costs at least \(K>d/2\) in both symmetric coefficients. On grade \(K\) the norm increment has order at least \(K\), so the same multiplier law and final expression follow. The induction constant cancels in the ratio in both cases. These calculations are uniform under unramified extension, using the two line factors if the inducing algebra splits.
\end{proof}

\begin{lemma}[Transfer from high scalar tests to tame resultants]\label{calcs:F5.8}\label{calc:255ua}
Consider two quartic coefficient fields with their labels at depth \(d<b=2e\), with the same central restriction. We need only the ordinary law on increments of order \(>d/2\); formal norm extensions of these data are allowed. Suppose their high scalar standards \eqref{calc:257b} agree at height \(b\) over unramified extensions of arbitrarily large degrees, with trace characters and normed labels. The degrees may all be even. Then over every finite tame extension \(J/F\), with \(r=e(J/F)\), the normed data have equal resultant expressions at every scalar and quadratic coefficient of depth \(t\ge rb\) with ordinary label.
\end{lemma}
\begin{proof}
These expressions are
\begin{equation}\label{eq:calculation-322}
\fitmath{.86\linewidth}{\psi_J(s\Tr\alpha)\,
      \lambda_\alpha(\det(G+\alpha))^{-1}
          \Lambda_G\big(N(1+\alpha/G)\big)^{-1},}
\end{equation}
where \(s\) is the test rank; source norms, traces and labels after extension are taken on the tensor algebras. For an actual quartic this is the high standard or high pair divided by \(w_J(S)^4\). For the pair, use Proposition~\ref{calc:255bc} and the high quadratic formula for its actual reference: for unequal ramified depths divide the two-resultant expression by the high ordinary standard squared, for a dominating scalar use the shifted formula, and for unramified induction use its upper formula in Proposition~\ref{calcs:A2.6}. In each case the high quadratic reference contributes exactly \eqref{eq:calculation-322} in rank two after division by \(w_J(S)^2\).

We use the signed list given by one quartic minus the other, and put
\begin{equation*}
\fitmath{.987\linewidth}{R(q)=\prod_\alpha N(1+q\alpha),\qquad
                 A=\sum_\alpha\Tr\alpha .}
\end{equation*}
For each scalar coefficient of order \(-b\) vary the character by all lines of height \(\le b/2\), which do not change the ordinary coefficient. It follows from the hypothesis that \(R(q)-1\) has order \(>b/2\) for every \(q\) of order \(b\) in the indicated unramified fields. This holds coefficientwise with weight \(b\) on \(q\): after truncation a nonzero lowest-weight residue polynomial cannot vanish over arbitrarily large residue fields on all nonzero arguments. Hence at any \(t\ge rb\) on \(J\) the test argument in the quotient of \eqref{eq:calculation-322} is ordinary, since every term has positive degree. The remaining identity uses only the reciprocal eigenvalues of the test.

For any multiset of reciprocals \(q_j\) of orders \(\ge b\) over the ground, with symmetric functions over the ground, define
\begin{equation}\label{eq:calculation-323}
\fitmath{.86\linewidth}{\mathcal{D}(\{q_j\})=
   \psi_F\!\left(\sum_j\big[A-(R(q_j)-1)/q_j\big]\right)
   \prod_\alpha\lambda_\alpha\!\left(\prod_j(1+\alpha q_j)\right)^{-1}.}
\end{equation}
This extends regularly over zero and equals one on an all-zero list since \(R'(0)=A\). For single entries in unramified extensions it is a trace phase of a polynomial in the normalized digits, with zero constant, by the truncated-series argument of Lemma~\ref{calc:255tj}. The hypothesis says that for arbitrarily large degrees it vanishes as a phase on a nonzero leading digit. Lemma~\ref{lem:bounded-diff}(3) gives the identity over all degrees and at zero leading digit too; all terms are polynomial and there is no constant trace obstruction. Thus single entries of any order \(\ge b\) over all unramified extensions satisfy \eqref{eq:calculation-323}.

Take now a list whose monic after scaling the roots by \(\varpi^{-b}\) has separable residue polynomial. It factors into unramified orbits. The value \eqref{eq:calculation-323} on an orbit is exactly the single-entry value over its unramified field by trace and norm, with no raising to the orbit length. Therefore \eqref{eq:calculation-323} is one there. It is one on all lists: in the scaled elementary symmetric coefficients it is again a regular polynomial trace phase to the required finite precision. For the series in \(R\) this follows by the integral Newton identities for power sums, and in each character argument by direct expansion. Perturb any given scaled monic along a line of coefficients to one with separable residue, using an odd residue extension if needed. Over all further residue extensions the only possible exceptions are the boundedly many zeros of the discriminant on this line. The consecutive-gap argument of Lemma~\ref{lem:bounded-diff}(2) applies at any fixed two-power denominator: on Teichm\"uller units the additive trace polynomial has frequencies of bounded binary weight, whereas a function supported on boundedly many points satisfies an invertible recurrence for its Fourier coefficients. Hence its nonzero-parameter values vanish. The zero value follows by summing over all nonzero parameters at sufficiently large odd degrees, since the nonconstant frequencies then miss zero. Odd degrees descend the specialization. This proves \eqref{eq:calculation-323} without a separability hypothesis.

Finally take the list of all conjugates to \(F\) of the reciprocal test eigenvalues over \(J\). The quotient of \eqref{eq:calculation-322} is precisely \eqref{eq:calculation-323} on this list by transitivity, using the common centre to cancel \(\det G\). The scaled additive character is the trace under a tame extension. This proves the lemma. In particular equality of high scalar expressions detected over extensions of even unramified degree suffices on the ground, even though merely squaring a particular sign there would not suffice.
\end{proof}

\subsection{The period-four type and the Swan-two correspondence}

\begin{proposition}[The period-four type and its quadratic root numbers]\label{calcs:F5.9}
For the period-four family
\(\beta=aT^{-2}+\diag(u,v,0,0)T^{-1}\), with \(a,u,v\) units and \(T^4=\varpi\), the characteristic polynomial is
\[
\left(X^2-a^2/\varpi\right)^2-(auv/\varpi)X.
\]
Write \(b=\bar a^2\), \(A=\overline{auv}\), and normalize the
quartic centre to one. With a normalized Swan-one quadratic test
of trivial centre, standard root \(-1\) and leading square \(b'\),
the compact roots are
\[
 w(\Pi)=C^2,\qquad C^4=\Psi(A/b),\qquad
 w(\Pi\times\tau)=
 \begin{cases}
 -C & b'=b,\\
 \Psi(A/(b+b')) & b'\ne b.
 \end{cases}
\]
All four choices of \(C\) occur, each at a unique unramified
normalization of the given type with centre one.
\end{proposition}
\begin{proof}
Take the shift \(T\) with superdiagonal ones and lower-left entry \(\varpi\), and \(D=\diag(u,v,0,0)T^{-1}\) with unit lifts \(u,v\). Put \(\beta=aT^{-2}+D,\ c_0=a^2/\varpi,\ k_0=auv/\varpi,\ H_0=\beta^2-c_0\). Here \(k_0\) is a field element, distinct from the critical exponent used above. Eliminating the last two coordinates of \((L-\beta)e=0\) gives the exact characteristic polynomial
\((L^2-c_0)^2-k_0L\).
In particular \(H_0^2=k_0\beta\). The two leading residues are
\begin{equation*}
\fitmath{.987\linewidth}{b=\bar a^2,\qquad A=\overline{auv}.}
\end{equation*}
Both parameters range independently over \(k^\times\). The proofs below distinguish the full product \(\overline{uv}\), including when the residue field is larger than \(\mathbf F_2\).

We use the physical basis \(f=(1,\beta,H_0,\beta H_0)\), of chain weights \(0,-2,-3,-5\), one in each grade modulo four. Here \(\gamma=\diag(G_0,G_0)\), \(G_0=\left(\begin{smallmatrix}0&c_0\\1&0\end{smallmatrix}\right)\), is a quadratic approximation and \(\beta-\gamma=E_{32}+k_0E_{24}\) has chain degree \(-1\). The defining sequence gives \(J^1=1+\frP\), \(H^1=(1+\frP\cap\End_{F[\gamma]} F^4)(1+\frP^2)\), with simple character \(\theta=\theta_\gamma\psi_{\beta-\gamma}\). Take \(\theta_\gamma\) trivial on the indicated centralizer units and equal to \(\psi_\gamma\) on \(1+\frP^2\). These laws agree since \(\Tr_{F[\gamma]/F}(\OO_{F[\gamma]})\subset\pp\). On the centralizer-order radical the reduced trace into \(F[\gamma]\) is in its maximal ideal. These are the simple-character and Heisenberg groups from this level-one quadratic approximation.

The quotient \(J^1/H^1\) is a symplectic \(k\)-plane. In degree one the quadratic centralizer imposes two equalities between opposite residue coordinates, leaving dimension two. On its upper line the centralizer element \(1+x(E_{23}+c_0E_{14})\) has determinant one over \(F[\gamma]\); its simple character is \(\Psi(\bar x)\). The trace upper law on \(N\cap(1+\frP^2)\) is the standard generic character because \(\beta\) is Hessenberg with subdiagonal ones. Consequently the finite Heisenberg representation has a one-dimensional line with the correct upper character, by the polarization on the upper line. Take a unit vector \(e\) on that line and its dual. Its matrix coefficient \(\mathcal J\) on the extended type group, extended to \(NJ\) by the left Whittaker character and by zero elsewhere, gives the normalized compact Whittaker seed. On \(J^1\) it vanishes outside \((N\cap J^1)H^1\). See \cite{PaSt08} for the Whittaker and Bessel realization of maximal simple types.

For \(\Delta\in F\) of valuation \(-1\), a field endpoint needed in both comparisons is
\(\theta(1+H_0/\Delta)=\Psi(\overline{k_0/\Delta})\).
Indeed \(H_0=L+k_0E_{34}\), where \(L=E_{31}+E_{42}+k_0(E_{23}+c_0 E_{14})\) commutes with \(\gamma\). Divide by \(1+L/\Delta\) first. The quadratic simple character contributes \(\psi(k_0/\Delta)\), since the product error is in \(1+\frP^3\). The perturbation contributes \(\psi(2k_0/\Delta)=1\). All the signs here are computed before passage to the residue field.

For a different leading square \(b'\in k^\times\), choose a lift
\(\widetilde b'\) and take \(\beta_s^2=c'=\widetilde b'/\varpi\).
Then \(v_F(c_0-c')=-1\). Now put \(\Delta=c_0-c'\), \(H=\beta^2-c'\), \(d=-\Delta\), and translate the seed on the right by \(M=\left(\begin{smallmatrix}I&dI\\0&I\end{smallmatrix}\right)\). We use the \(j=1\) JPSS chart on the original side with the extra row \(x=(x_1,x_2)\), and the \(j=0\) chart on the dual side, with \(P_0(h)\) as above. In the new cyclic coordinates \((1,\beta,H,\beta H)\) multiplication by \(H\) has blocks \(\left(\begin{smallmatrix}0&U\\I&V_1\end{smallmatrix}\right)\), where \(U=-\Delta^2 I+k_0 G_{c'}\), \(V_1=2\Delta I+k_0E_{12}\) and \(G_{c'}=\left(\begin{smallmatrix}0&c'\\1&0\end{smallmatrix}\right)\). The matrix \(U\) thus belongs to the test field. For \(B=U^{-1}\) and \(t=hB^{-1}\), the exact dual factorization in physical coordinates is
\(P_0(h)M=n_+((V_1+dI)t^{-1})\diag(I,t)M_{H^{-1}}\).
Here the upper value is \(\psi(\Delta(t^{-1})_{21})\).

\proofstep{1}{Support in the two determinant shells}\hypertarget{proofstep:7075012}{}  In the direct integral the last covector is fixed. The left upper unipotent leaves this covector unchanged, while every element of the extended type group translates the entire ideal chain by an integer. Equality of the covector images on all ideals forces translation zero. In the dual integral remove the upper rectangle and the right field factor in the displayed identity. Now \(\diag(I,t)\) fixes the first vector, as does every left upper unipotent. Thus the translation is again zero and \(v_F(\det g)=v_F(\det t)=0\) in the respective charts. Both fixed objects force residue scalar one. The right field factor preserves the full support bound even at the mark where it acts by an operator. For \(h=tB\) the sole dual determinant valuation is four at a different leading square or depth zero and three at the mark. This determines the conductor without assuming a pair formula. On the test support after the \(N_2\)-quotient these determinant shells have \(g,t\) in a scalar unit times the quadratic pro-Iwahori \(I_s^+\) (diagonal \(1+\pp\), lower entry in \(\pp\)). The compact type at lattice translation zero has scalar residue on all four grades. The fixed last row in the original chart forces this scalar to be one, and the determinant removes the remaining test residue unit. After moving \(M\) through the original matrix, its third row starts \(x_1,x_2,1+d x_1\) and its last row is \(e_4^t\). The radical conditions force \(x_2\in\pp,\ x_1\in\pp^2\). Conversely set \(X=\left(\begin{smallmatrix}x_1&x_2\\0&0\end{smallmatrix}\right)\). Removing the translated column yields the factor with blocks \(I-dX,-d^2X; X,I+dX\). Its only possible entry outside \(1+\frP^2\) is \(14\), removable by a left upper element with zero generic exponent. The two contributions \(-d x_2,d x_2\) to the trace cancel, and \(d g_{21}\) cancels the difference of the ordinary quadratic traces. The ordinary coefficient is therefore \(C_H q^{-2}\), using self-dual measure for the standard \(\psi\) of conductor ideal \(\pp\).

On the dual shell the fixed first vector and determinant likewise remove the residue scalar in \(t\). Then \(\diag(I,t)\in1+\frP^2\), where the bottom trace is that of \(G_0\). The residual phase is \(\psi(\Delta t_{21}(1-(\det t)^{-1}))=1\). The right field endpoint is scalar on the type, and the test endpoint \(U=-\Delta^2(I-k_0G_{c'}/\Delta^2)\) has only its central value since \(2k_0 c'/\Delta^2\in\pp\). Thus the quartic central phase is \(\omega_\Pi(\Delta^{-1})\Psi(\overline{k_0/\Delta})\,\omega_\tau(-\Delta^{-2})\). The determinant weight is \(q^{-4s}\) in the dual coefficient. For the two trivial centres this is \(\Psi(A/(b+b'))\).

For the matching test take \(c'=c_0\) without translation. In the preceding polynomial calculation \(U=k_0G_0\), \(V_1=k_0E_{12}\), \(\delta=M_{H_0^{-1}}\). The upper factor has trivial generic character, and \(\diag(I,t)\in1+\frP^2\) still has the opposite ordinary trace to the test. The determinant of \(U^{-1}\) has valuation three. In the original coefficient the raw radical conditions initially allow \(x_1,x_2\in\pp\); \(x_1\in\pp\setminus\pp^2\) has a nonzero grade-one \(31\)-entry and zero opposite \(42\)-entry, outside the support \((N\cap J^1)H^1\) of \(\mathcal J\). Hence the ordinary coefficient is still \(C_H q^{-2}\). The matched central value is
\(C\,\lambda_\tau((k_0\beta_s)^{-1})\), where \(C=q^{1/2}\mathcal J(\delta)\). This reduces the matched calculation to a single finite Fourier operator.

Here is the normalization of that operator. Write \(Q(x)=1+xE_{23}\), \(R(y)=1+(y/k_0)E_{31}\) for residue lifts. They give the two Heisenberg directions and their commutator pairing is \(\Psi(\overline{c_0/k_0}\,xy)\). The type actions satisfy
\(\delta Q(x)\delta^{-1}=\Psi(x)R(x)\), \(\delta R(y)\delta^{-1}=\Psi(y)Q(-y)\).
Indeed the first matrix has additional term \(xE_{34}\) of ordinary value \(\Psi(x)\); the second is \(1+c_0yE_{14}\) and the centralizer upper element already evaluated supplies its value relative to \(Q(-y)\). In the orthonormal basis \(e_j=R(j)e\), the matrix of \(\delta\) is \(Cq^{-1/2}(\Psi(-\overline{c_0/k_0}\,jm))_{j,m}\). This gives \(|C|=1\) and \(\Lambda(\delta^2)=C^2 I\), since Fourier inversion sends \(j\) to \(-j=j\) on \(k\). Now \(\delta^2=k_0^{-1}\beta^{-1}\), and the field endpoint at \(\Delta=c_0\) gives
\begin{equation*}
\fitmath{.987\linewidth}{C^4=\omega_\Pi(k_0^{-2}c_0^{-1})\,\Psi(\overline{k_0/c_0}),
\qquad
w(\Pi)=\Lambda(\beta^{-1})=\omega_\Pi(k_0) C^2 .}
\end{equation*}
For the standard-factor identity use the Godement--Jacquet trace coefficient of the Heisenberg type and a trace-linear test on \(1+\frP^2\). Its Fourier support is \(\beta(1+\frP)\); the central-point volume factor is \(q^{-2}\). Since \(\beta^{-1}=k_0\delta^2\) acts by a scalar, the normalized Heisenberg trace vanishes away from \(H^1/(1+\frP^2)\). On the \(q^2\) remaining classes the simple character cancels the Fourier trace: choose centralizer-radical representatives and use \(\psi(\tr\gamma l)=1\) there. The trace of \(\beta\) is zero. This gives the second formula with its sign.

For a test of centre one and standard root \(-1\),
\(\lambda_\tau((k_0\beta_s)^{-1})=-1\) by the ordinary standard
formula, since \(\Tr\beta_s=0\). For centre one on the source
we have \(C^4=\Psi(A/b)\). The unramified characters preserving
this centre have uniformizer values \(t\in\mu_4\) and multiply
\(C\) by \(t^3\), since \(v_F(\det\delta)=3\).
This proves the asserted compact formulas.
\end{proof}

\begin{proposition}[Compact classes at Swan two]\label{calcs:F5.10}
Every compact quartic of depth \(1/2\) and trivial unramified
stabilizer has the period-four normal form of
Proposition~\ref{calcs:F5.9}. The parameters and the tame central
action give exactly \((|k_F|-1)^3\) inertial classes.
\end{proposition}
\begin{proof}
\proofstep{1}{Reduction to the two parity sums}
Take a maximal simple type by \cite{BK}. By
Proposition~\ref{prop:quartic-automorphic-self-twists} its
parameter field is totally ramified of degree four. The lattice
chain consists of consecutive fractional ideals since it is
normalized by the field and has rank one over it. Thus the
period is four and depth \(1/2\) gives level two. Its degree \(-2\) leading shift is invertible on each of four one-dimensional grades. The residue of \(\varpi\beta^2\) is a common scalar, since the residue field of the parameter field is \(k\). Choosing cyclic grade bases puts the leading term into \(aT^{-2}\), where \(\bar a^2\) is that scalar. In degree \(-1\), conjugation by \(1+\diag(x_i)T\) changes the four coefficients by \(a(x_i-x_{i+2})\) up to a cyclic indexing. It therefore reduces them to \(u,v,0,0\) while preserving the two parity sums. If just one sum vanishes, the degree-one symbol of the field element \(\varpi\beta^2-a^2\) is nonzero and singular; field multiplication is a uniform lattice translation and cannot have such a symbol. If both vanish, the coefficient is congruent to \(aT^{-2}\) modulo the order. A nonscalar alternating residue diagonal then commutes with it modulo the order and lies outside the field centralizer plus the radical, contradicting simplicity. Thus both sums are nonzero. Rescaling the two parity bases changes them to \(lu,l^{-1}v\), leaving just their product.

\proofstep{2}{Existence and the critical exponent}\hypertarget{proofstep:7084898}{}  Conversely every root has valuation \(-1/2\): for a different valuation \(x\), the polynomial would give \(2\min(2x,-1)=x-1\), impossible in either strict range. Thus \(H_0\) has valuation \(-3/4\), so every root has degree four. The companion basis gives the stated chain. A commuting residue diagonal modulo grade \(-1\) has period two. For commutation modulo grade zero one must cancel its commutator with \(D\) by a commutator with the leading shift. The latter has both parity sums zero, whereas the former has sums equal up to sign to \(u,v\) times the difference of the diagonal digits. Thus the diagonal must be scalar. Nonconstant alternating diagonals realize grade \(-1\), proving the critical exponent is exactly \(-1\). The repeated companion \(\gamma\) is minimal since its valuation over the quadratic field is \(-1\). This checks the defining step in both directions. The pairing of \(Q(x),R(y)\) is nondegenerate, giving modulus \(q^{-1/2}\) for the normalized matrix entry at the mark by Fourier inversion. The direct row lattice has measure \(q^{-2}\) since its exponents are \(2,1\) at conductor ideal \(\pp\). The two dual weights \(q^{-2},q^{-3/2}\) leave exactly the unit factor and \(q^{1/2}\) required in the two evaluations.

\proofstep{3}{The group and character after reduction}
Let \(\mathfrak A\) be the order and \(\frP\) its radical.
After the preceding conjugations the initial coefficient
\(\beta_*\) satisfies \(\beta_*-\beta\in\mathfrak A\) for
a representative of Proposition~\ref{calcs:F5.9}. Indeed a
change of unit lift in the two negative grades raises the
corresponding order by at least four. Put
\[
 D_*=F[\beta_*],\qquad
 \Pi_*=\varpi(\beta_*^2-c_0),\qquad \Pi_0=\varpi H_0.
\]
The cross terms give \(\Pi_*-\Pi_0\in\frP^2\).
Thus both elements have chain degree one and are uniformizers
in their respective fields. In particular
\(\Pi_*\Pi_0^{-1}\in1+\frP\).

Use the same quadratic approximation \(\gamma\) for both
strata, since \(\beta_*-\gamma\in\frP^{-1}\).
Write \(B_\gamma=\End_{F[\gamma]}(F^4)\). In the physical
basis of Proposition~\ref{calcs:F5.9},
\(H_0-k_0E_{34}\in B_\gamma\) and
\(\varpi k_0E_{34}\in\frP^2\). Hence every element of
\(\pp_{D_*}\) lies in \((B_\gamma\cap\frP)+\frP^2\):
modulo \(\frP^2\) its symbol is a ground multiple of that
of \(\Pi_0\). This accounts for the field part of the
recursive groups. At critical exponent \(-1\) the defining
sequence of \cite{BK} gives in both cases
\[
 H^1=(1+(B_\gamma\cap\frP))(1+\frP^2),\qquad
 J^1=1+\frP .
\]
On the centralizer factor the quadratic character factors
through the determinant over \(F[\gamma]\), with image of
the group in \(1+\pp_{F[\gamma]}\). Already the intersection
with \(1+\frP^2\) maps onto this whole unit group by one
diagonal slot in the two quadratic blocks. The prescribed
\(\psi_\gamma\) there is trivial since
\(\Tr_{F[\gamma]/F}(\OO_{F[\gamma]})\subset\pp_F\).
Thus the quadratic simple character is unique.
The final perturbations \(\psi_{\beta_*-\gamma}\) and
\(\psi_{\beta-\gamma}\) coincide on \(H^1\), as
\(\tr(\mathfrak A\frP)\subset\pp_F\).

The Heisenberg representations therefore agree. The extended
groups agree as well, since
\[
 D_*^\times J^1=\langle\Pi_0\rangle\,\OO_F^\times J^1
                 =F[\beta]^\times J^1 .
\]
Modulo \(J^1\) the group is the product of the infinite cyclic
uniformizer group and \(k^\times\). Here the field multiplicity
is one, so the extended types restrict to the Heisenberg
representation itself. By Schur's lemma any two extensions
differ by a character of this quotient. Tame determinant twists
realize every residue character since fourth powering permutes
the characters of \(k^\times\), and unramified twists vary the
uniformizer value freely since \(v_F(\det\Pi_0)=1\).
Thus \(b,A\) and the tame centre give at most \((q-1)^3\)
compact inertial classes.

\proofstep{4}{Separation by the marked factors}

To see separation, first fix the central action on units,
which distinguishes the tame twists by fourth powering.
Remove it and normalize the centre to one. Two representatives
of the same inertial class then differ by an unramified twist of
order dividing four. The conductor-eleven test determines \(b\).
The unequal-square values in Proposition~\ref{calcs:F5.9} are
unchanged by the twist, since their exponent is four. They
recover \(\Psi(Ax)\) at every nonzero \(x\ne1/b\).
At \(1/b\) use the fourth power of the matched value. The
trace pairing determines \(A\), also for \(|k_F|=2\).
The unramified stabilizer is trivial by the central character
and the odd exponent three at the mark. This proves the count.
\end{proof}

\begin{proposition}[Swan-two correspondence by odd tame descent]\label{calcs:F5.11}\label{calc:255xr}
Over every dyadic field, the Swan-two compact quartics with trivial unramified stabilizer admit a two-sided correspondence preserving the determinant and all individual signed scalar and quadratic factors, including full scalar-twist orbits. It is obtained by odd tame descent from the construction at odd \(m\ge5\) and is independent of the chosen tower; no bounded converse at \(m=1\) is required.
\end{proposition}
\begin{proof}
We use Proposition~\ref{prop:fixedmark} and Theorem~\ref{thm:signs}
only at the enlarged odd index \(m'=r\ge5\). The requisite bounds
are verified in steps (1) and (2) of the proof of
Proposition~\ref{calcs:F5.12}, independently of either small
minimum. Proposition~\ref{calcs:F5.1} is also used only upstairs.
The ground argument requires just the compact normal form
and the compact signs.

Take one minimum member on each side. The centres are tame by depth. By tame and unramified twisting normalize them to one. This is possible since fourth powering on the residue characters is bijective. We use the compact normal form of Proposition~\ref{calcs:F5.9} and the proof of Proposition~\ref{calcs:F5.10}. In its notation put
\begin{equation*}
\fitmath{.987\linewidth}{c_0=a^2/\varpi,\qquad k_0=auv/\varpi,\qquad
 H_0=\beta^2-c_0,\qquad H_0^2=k_0\beta .}
\end{equation*}
Here \(a\) and the product \(uv\) can be chosen as fixed lifts of arbitrary nonzero residue elements. The compact signs are indexed by
\begin{equation*}
\fitmath{.987\linewidth}{C^4=\Psi(\overline{k_0/c_0}),\qquad
 w(\Pi)=C^2 .}
\end{equation*}
All four values of \(C\) occur by the unramified twists preserving the centre. Fix a quadratic test \(T\) with \(\gamma^2=c_0\), trivial centre and \(w(T)=-1\). Write its compact label as \(\chi\). Every Swan-one test is such a test at some leading square, followed by a tame and unramified twist, by the ordinary quadratic description at \(a_{\rm ord}=1\).

We recall the separating comparisons on the compact side alone. At the test \(T\) the value against its dual is \(-C\). At a different leading square \(c'\), with trivial centre and \(\Delta=c_0-c'\), it is \(\Psi(\overline{k_0/\Delta})\). The matched exponent is three, the unmatched exponent four. Thus the marked square, \(C\), and all the digits \(\Psi(\overline{k_0/\Delta})\) are recovered. The missing nonzero argument \(1/c_0\) is supplied by \(C^4\). Residue trace duality recovers \(\overline{\varpi k_0}\), also over the binary field. Consequently these are a finite list of distinct compact inputs with centre one. The only counts used here are the compact normal form and its character extensions.

\proofstep{1}{Ground support and scalar tests}\hypertarget{proofstep:7091555}{}
For a scalar \(\mu\) of positive height \(h\), take an ordinary
coefficient \(C_\mu\). The upper calculation of \eqref{calc:257b}
uses only the ordinary group \(1+\frP^2\) here, since
\(2h\ge2\). The unit \(1+\beta/C_\mu\) has increment of
grade \(4h-2\), and its ordinary phase is trivial by
\(\Tr(\beta^2)/C_\mu=4c_0/C_\mu\in\pp_F\).
Also
\[
 N(1+\beta/C_\mu)=(1-c_0/C_\mu^2)^2+k_0/C_\mu^3
                \in U_F^{h+1}.
\]
The root is therefore \(w(\mu)^4\), including \(h=1\).
At height zero the tame variation is inverse evaluation on
\(N\beta=c_0^2\), by the same standard integral.

For a depth-zero quadratic tensor input \(S\), compare
with \(1\boxplus\omega_S\). Use the two charts of
Proposition~\ref{calcs:F5.9} with the auxiliary choice \(c'=0\),
\(\Delta=c_0\), \(d=-c_0\). Here
\(U=-c_0^2 I+k_0 E_{21}\) is a scalar times a first
congruence element. The factorization with \(H=\beta^2\)
is a matrix identity and holds also at this choice.

We give the support check using the source alone. Write
\(I^+\) for the pro-Iwahori in that proof. On the direct
side the last row forces translation zero and residue scalar one.
The third row then gives \(x_2\in\pp_F\), \(1+d x_1\in1+\pp_F\),
so \(x_1\in\pp_F^2\). With \(X\) as there put \(B=I+dX\).
The lower unipotent with lower-left block \(-B^{-1}X\)
belongs to \(1+\frP^2\) by the weights \((0,-2,-3,-5)\).
Right multiplication removes the lower-left block and leaves
upper-left block \(gB^{-1}\). Since \(B\in I^+\), the upper
block triangular support now forces \(g\in N_2 I^+\).
On the dual side remove the upper rectangle and the field
endpoint. The first vector forces the same translation and
residue scalar, so \(t=hU\in N_2 I^+\).
Put \(K_1=1+\pp_F M_2(\OO_F)\). Use the finite cuspidal
vector and the section on the lower Borel times \(K_1\) for
\(1\boxplus\omega_S\). Its Whittaker integral at one is the
volume of the upper subgroup in \(K_1\) by triangular elimination.
The two normalized vectors agree on \(N_2 I^+=N_2 K_1\)
by the upper character and right \(K_1\)-invariance.
The extra factor \(U^{-1}\) in the dual contributes the common
central scalar \(\omega_S(-c_0^{-2})\).

For the direct integral take lower triangular \(g\in K_1\)
and put \(\zeta=1+d x_1\). The removed lower block has
grade at least three and acts trivially. The remaining matrix is
\[
 n_+(d gB^{-1})\diag(gB^{-1},B).
\]
Both diagonal blocks together lie in \(1+\frP^2\).
Adding their ordinary trace to the left upper exponent gives
\[
 (d+c_0)g_{21}/\zeta+d x_2(1-g_{11}/\zeta)\in\pp_F .
\]
The test value is one. Thus the direct integral is the positive
quotient volume of \(N_2 I^+\) times \(q^{-2}\), the self-dual
volume of \(\pp_F^2\oplus\pp_F\). Both measures and determinant
powers agree in the comparison. Multiplicativity gives
\(w(\Pi)w(\Pi\omega_S)=w(\Pi)^2\omega_S(c_0^2)^{-1}\).

For every other positive quadratic depth \(t\ge1\) use the
compact vector calculation of Proposition~\ref{calcs:E4.39},
including its endpoint. Its source vector is the one just
constructed, written in the basis
\((1,\varpi\beta,\varpi H_0,\varpi^2\beta H_0)\)
before the rescaling there. Here \(m=a=\delta=1\).
For \(t>1\) the lower factors have physical grade strictly
above two and the principal diagonal factors have grade at
least four. At \(t=1\) the rescaled weights in period-four
grades are \(0,2,5,7\). Thus the integral lower off-diagonal
block has grade at least three. For the repeated lower entry
of grade two the ordinary phase is \(\psi_F(2\varpi c_0 x)=1\)
for \(x\in\OO_F\). In particular the quartic vector and the
reference for \(1\boxplus1\boxplus1\boxplus1\) have the same
lower invariance and repeated lower triangular action.
On \(K_1\times K_1\) both have the trace law at \(Z,Z\),
\(Z=e_{21}\), for \(\psi_1(x)=\psi_F(\varpi^{-1}x)\),
after the probability projection of Proposition~\ref{calcs:E4.39}.

At this endpoint take the integral test companion \(Z'\)
at scale \(\varpi\) for \(S^\vee\), so the test vector of
\(S\) has the opposite ordinary law. If \(S^\vee\) is
scalar-minimal this is the unramified quadratic type.
Otherwise write \(S^\vee=\tau_0\mu\) with scalar-minimal
core \(\tau_0\), scaled companion \(Z_0\) and
\(\mu\) of height one.
For the Swan-one core \(K_1\) is contained in its ordinary
group. For the depth-zero core use an integral regular
generator before scaling. The lower triangular part of \(K_1\)
then acts trivially on the scaled finite vector, and the upper
value is given by left equivariance. In both cases the values
on \(K_1\) are the opposite trace at \(Z_0\), by upper times
lower elimination. The inverse determinant twist gives the
opposite trace at \(Z_0+\varpi C_\mu I\), since products
of two increments lie in \(\pp_F^2 M_2(\OO_F)\).
The upper shear by the unit \(\varpi C_\mu\) puts
the sum in companion form and preserves \(K_1\). Projecting to
the opposite trace law at \(Z'\) therefore keeps value one.
In every case \(Z'_{21}=1\) and \(\det Z'\) is a unit.

In the notation of \eqref{calc:275a} take
\(H=e_{12}\), \(Q=-(\det Z')I+(\tr Z')Z\) and
\(Q'=Q(1+(\tr Z')H)\), so \(Z'=Z+QH\).
The two cuts there have \(l=b=1\). The direct representatives
are in \(K_1\), with constant product
\(\psi_1(\tr(HQ))\) by the opposite trace laws.
In the dual the column matrix lies in
\(Q'-Q+\pp_F M_2(\OO_F)e_{22}\) and
\(g\in N_2K_1(-Q'^2)^{-1}\).
After left upper elimination the two diagonal blocks are
congruent to \(-Q'^{-1}\) modulo \(\pp_F M_2(\OO_F)\).
Its upper factor is \(1-(\tr Z')H\) and the repeated lower
factor is \(-Q^{-1}\). Removing these and the integral lower
block leaves the common \(K_1\times K_1\) law.
Thus the comparison with the principal series gives \(w(S)^4\)
also at the endpoint.

\proofstep{2}{Lifting the datum}\hypertarget{proofstep:7092625}{}  Choose \(K/F\) by Lemma~\ref{lem:odd-large-tower}, with
\(n=[K:F]\) prime to \(q^2-1\), large ramification index
\(r\) and \(\pi_K^r=\varpi\). We use trace additive characters. At the top \(m=u=\delta=r\) in \eqref{calc:254a}. Indeed the embedded coefficients \(\gamma,\beta\) give
\begin{equation*}
\fitmath{.987\linewidth}{b=\varpi\beta,\quad z=\varpi\gamma,\quad
 y=\varpi H_0,\quad y^2=\varpi k_0 b,\qquad
 b_K=\pi_K^{-(r-1)/2}b,\quad z_K=\pi_K^{-(r-1)/2}z,\quad y_K=y.}
\end{equation*}
The four orders in the scaled basis are \(0,2,r,r+2\), distinct modulo four. In particular the quartic is a field and its approximation has odd order \(r\). For \(E=F[\gamma]\), Proposition~\ref{prop:tamelabel}
gives the embedded coefficient \(\gamma\) and the full label
\(\chi_K=\chi\circ N_{EK/E}\), since an odd Galois group has
trivial permutation determinant. In particular
\(\chi_K(x)=\chi(x)^n\) for \(x\in E^\times\), including the
valuation value. This also applies to any Swan-one test with a
different leading square and to its tame and unramified twists.

The recursive prescription of \eqref{calc:255a} at \(j_K=(r+1)/2\) is invariant. Its restriction to principal scalars is trivial by the central restriction of \(\chi\), the trace-zero relative generator and the zero matrix correction on scalars. Extend to principal units invariantly. Indeed any extension can be multiplied over the tower group and the unique odd-degree root taken on the two-primary values. In fact if \(\rho\) denotes the recursive prescription on the principal group beginning in grade \(j_K\), the extension is \(x\mapsto\rho(N_{F[\beta]K/F[\beta]}x)^{1/n}\). Ground principal units embed at grade at least \(r\ge j_K\). Invariance gives agreement on grade \(j_K\) and forces this formula on the whole principal group. We use trivial residue action.

We check the valuation normalization. For \(v_F\Delta=-1\),
\begin{equation}\label{eq:calculation-324}
\fitmath{.86\linewidth}{\lambda_K(1+H_0/\Delta)=
                          \Psi(\overline{k_0/\Delta})^n .}
\end{equation}
Apply \eqref{calc:255a} at \(x=Y/(\varpi\Delta)\) in the auxiliary algebra, using the unscaled basis. Here \(Y^2=\varpi k_0 z,\ G=Y/z\). The relative norm is \(1-k_0\gamma/\Delta^2\), with ordinary character value one since \(2k_0c_0/\Delta^2\in\pp_F\). The relative trace of \(Gx\) is \(2k_0/\Delta\), also killed. The difference between actual multiplication by \(y\) and multiplication by \(Y\) in \(1,b,y,by\) has only the last column, sending \(by\) in the difference to \(\varpi^2 k_0 y\). After division by \(\varpi\Delta\) and multiplication by \(\beta\), its trace is \(k_0/\Delta\), proving \eqref{eq:calculation-324}.

Since \(H_0^{-4}=k_0^{-2}c_0^{-1}(1+H_0/c_0)^{-1}\), \eqref{eq:calculation-324} gives exactly the consistency condition for the two prescriptions
\begin{equation*}
\fitmath{.987\linewidth}{\lambda_K|_{K^\times}=1,\qquad
          \lambda_K(H_0^{-1})=C^n .}
\end{equation*}
The two valuations \(4,3r\) are coprime. Thus this determines the full invariant field action in the normalization of \eqref{calc:257a}. The compact construction gives an invariant compact class \(\Pi_K\). Invariance also follows directly by transporting the common basis, the recursive law and the graded parity in \eqref{calc:257a}.

\proofstep{3}{Comparisons on embedded tests}\hypertarget{proofstep:7095813}{}  We claim that the signed compact factors on the true lifted tests are the \(n\)-th powers of the ground values. Here are the details avoiding any small-level assumption in Proposition~\ref{calc:255tb}. We use dual tests for the equal-depth calculations.

\noindent\(\bullet\)\enspace For tame scalar twists, \(\lambda_K(\beta^{-1})=C^{2n}\) and the norm of \(\beta\) to the scaled ground field is \(c_0^2\). Thus \eqref{calc:257b} agrees with the ground standard and all its tame variations after powering.

\noindent\(\bullet\)\enspace At the mark, \eqref{calc:262a} uses \(H_0,-k_0\gamma\), and its trace factor is one. The first inverse value is \(C^n\), the second value is the \(n\)-th power of \(\chi(-k_0\gamma)=-1\). A further tame or unramified test change multiplies the second evaluation by the corresponding norm evaluation. Equivalently, for a positive test \(\tau\) in the tensor convention the ground second value is \(\lambda_\tau((k_0\gamma)^{-1})\). The sign on the argument is immaterial since \(-1\) is principal and the centre is tame. Changing the test label by such a twist leaves the recursive law unchanged.

\noindent\(\bullet\)\enspace At a different leading square take \(\gamma'^2=c'\), with actual label \(\chi'\), possibly twisted tamely or unramifiedly. In Lemma~\ref{calc:255aw} the displacement is the constant \(Q=-\varpi\Delta\) of order zero. It is already ordinary on the required intersection, which begins at \(a_{\rm ord}=(r+1)/2\). The integral of \eqref{calc:270d} has just the identity cell and \(Q_1=0\). Hence the quadratic pair square cancels the first quadratic label in Lemma~\ref{calcs:E4.40} and contributes \(\chi'_K(-\Delta)^2\) on the second. The last principal argument is \(1-k_0\gamma'/\Delta^2\) with trivial ordinary value as in \eqref{eq:calculation-324}. The quartic argument is \(\Delta+H_0\). This gives exactly the \(n\)-th power of \(\Psi(\overline{k_0/\Delta})\chi'(-\Delta)^2\), including the compact central factor in the dual-test convention.

\noindent\(\bullet\)\enspace For an irreducible depth-zero quadratic test use Proposition~\ref{calc:255as} at the top. With \(G\) an integral regular coefficient the quartic argument divided by \(\beta^2\) is \(1-\Tr(G)/\beta+N(G)/\beta^2\). Its increment has grade at least \(2r\) and the ordinary trace against \(\beta\) is killed since \(4\Tr(G)\) is in the maximal ideal and \(\beta^{-1}\) has positive order. The testing argument is \(c_0^2\) times a principal unit and the trace phase is trivial. This is the powered ground formula \(w(\Pi)^2\omega_{\tau'}(c_0^2)\) with \(\tau'\) dualized in the comparison.

\noindent\(\bullet\)\enspace Every other positive test depth is at least one. Upstairs it exceeds \(3r/4\). In Proposition~\ref{calc:255tc} one has \(e_2(\beta)=-2c_0\) integral, so the correction vanishes. The answer in the tensor convention is the fourth power of the test root, exactly as in the compact calculation above. The positive-slope power law applies to that test. In particular no orthogonal realization of the arithmetic quartic is needed at scalar height one.

These computations have the same conductors after scaling, by the compact conductor laws or unramified variation. The lift of a depth-zero supercuspidal remains of that kind since the residue degree is odd and the unramified quadratic inducing characters remain distinct on the tame quotient in the chosen towers. One may take \(r\) prime to \(q^2-1\).

\proofstep{4}{Arithmetic descent and exhaustion}\hypertarget{proofstep:7099420}{}  At \(m'=r\) the fixed-mark bijection of
Proposition~\ref{prop:fixedmark} supplies every signed comparison
by Theorem~\ref{thm:signs}. For equivariance, conjugate the
forward image of a parameter by a tower automorphism. The
trace additive character and the lifted mark are fixed. This
conjugate and the forward image of the conjugate parameter
have the same centre, small scalar factors and minimizing
tests with their individual factors. They agree by
Proposition~\ref{calcs:F5.1} at \(u'=m'=r\).
The inverse of this bijection is consequently equivariant as
well. Thus the arithmetic match of \(\Pi_K\) is invariant. Its determinant-one descent is unique. Indeed the scalar intertwiner obstruction is killed by four by taking determinants and by the odd group order by restriction and corestriction. After extension, fourth powering on the character group of the quotient fixes the determinant uniquely. Wild irreducibility is preserved. This gives a ground \(Y\) of Swan two. The arithmetic power law holds at every embedded test, since wild invariants vanish by the unequal ranks on wild inertia and the odd Galois permutation determinant is trivial.

Conversely let \(Y\) be any such ground input of determinant one. It has a minimizing Swan-one test without any Fourier count. At the last group \(W_F^{1/2}\), modulo the group just above it, \(Y\) and the Swan-one quadratics act by scalars, by the lower commutator bound and wild irreducibility. To count the possible scalars, take one finite Galois quotient
after unramified normalization of these finitely many inputs.
Write \(G_h\) for its last nonzero lower group and \(\pi\)
for a uniformizer upstairs. The map
\[
 g\longmapsto\overline{(g\pi-\pi)/\pi^{h+1}}
\]
embeds \(G_h\) additively in the residue field. Arithmetic
Frobenius acts there by \(x\mapsto c x^q\) on the image,
with a fixed \(c\ne0\) from the change of uniformizer.
There are therefore at most \(q\) fixed points. The same
bound holds on the dual since the kernel and cokernel of
Frobenius minus one have equal size. The trivial character and the \(q-1\) quadratic leading squares exhaust them, since different leading squares have pair Swan two and hence different final scalar characters. Thus one quadratic \(T\) cancels that of \(Y\). Thus \(S(Y,T)<4\). In the normalized Swan integral at the
start of \S\ref{sec:marks}, the integrand for \(d(Y,T)\)
equals that for \(d(T,T)\) wherever the normalized
restrictions agree. Elsewhere it is one and the latter
integrand is strictly smaller, since the identity endomorphism
is fixed. This occurs on a positive initial interval by wild
irreducibility and unequal ranks. Hence
\(S(Y,T)>2S(T,T)\ge2\), since \(S(T,T)\) is a positive
integer. We obtain \(S(Y,T)=3\).

At the top, \(Y|_{W_K}\) has the lifted mark with minimum
\(3r\) by tame scaling and the odd minimum criterion of
\eqref{calc:249a}. Its compact answer is invariant.

\proofstep{5}{The inverse on the two affine coefficients}
We give the averaging at this boundary directly, since
Lemma~\ref{lem:marked-presentation-descent}(1) assumes \(m>1\)
on the ground. Use the lifted ordinary mark and its full norm
label by Step~2 of Proposition~\ref{calcs:F5.1}. In the
unscaled coordinates of Step~2 above write
\[
 b^2=\varpi(a^2+y),\qquad y^2=A_*(b)+B_*(b)y ,
 \qquad \deg A_*,\deg B_*\le1 .
\]
Here \(b\) denotes the variable in the compact presentation,
and \(z=\varpi\gamma\) is fixed. Undoing the scaling of
\(b_K,z_K\) leaves \(y\) unchanged, so \eqref{calc:254a}
gives \(v_{EK}A_*(z)=r\), \(v_{EK}B_*(z)\ge j_K=(r+1)/2\).
In the basis \(1,b,y,by\) of weights \(0,2r,r,3r\)
the action of \(\beta=b/\varpi\) depends on these polynomials
only in its last column
\[
 \beta(by)=A_*(b)+(a^2+B_*(b))y .
\]
Galois acts on the coefficients alone in this presentation.

Compare with each conjugate at the same mark. Steps~4 and~5
of Proposition~\ref{calcs:F5.1} put the column difference
in grade at least \(1-j_K\), including when \(j_K\) is even.
This holds also for the difference from the coefficientwise
averages \(A_0,B_0\) since \(n\) is odd. The four weights are
distinct modulo four. Thus the two output terms cannot cancel,
and in particular
\[
 2v_{EK}((A_*-A_0)(z))\ge 3r+1-j_K>2r .
\]
Consequently \(v_E A_0(z)=1\), and \(v_E B_0(z)\ge1\)
since \(v_{EK}B_0(z)\ge j_K>0\).
Choose \(\varpi k_0=auv\) with residue equal to that of
the linear coefficient of \(A_0\). Replacing \(A_0,B_0\) by
\(\varpi k_0 X,0\) changes the last column in grades at least
\(4r-3r=r\) and \(2r+r-3r=0\), respectively.
This gives precisely the quartic of Step~2.

Throughout this change the quadratic action in the common
basis is fixed. An error of grade \(\ge1-j_K\) pairs trivially
with every increment of grade \(\ge j_K\), so
\eqref{eq:calculation-85} gives the same recursive character.
Steps~1--3 of Proposition~\ref{calcs:E2.1} realize the given
class at this coefficient. Its full field label is invariant
by the fixed-coefficient separation at \(u'=m'\) in
Proposition~\ref{calcs:F5.1}. Invariance fixes the principal
extension by Step~2, and the centre fixes the residue units.
By \eqref{eq:calculation-324} the remaining value at
\(H_0^{-1}\) is \(C^n\) for a unique allowed \(C\):
the fourth powers agree and raising to \(n\) permutes
\(\mu_4\). This recovers exactly one of the lifts.

Finally at each such tower the compact list maps injectively to the arithmetic classes. The separating ground comparisons above are still separating after an odd power, since at the normalized tests all values are of two-power order. Surjectivity was just proved. Since \(\gcd(n,q^2-1)=1\), we apply Lemma~\ref{lem:one-tower} to the powered identities just proved and to the common conductors obtained by varying unramified twists. This gives the signed comparison on every ground test. For a fixed arithmetic input, two
towers now give compact outputs with the same factors at every
ground test. Local converse identifies the outputs. Since each
map is bijective, its inverse too is independent of the tower.
The same comparison after transferring a tame or unramified
twist to the tests removes the choice in normalizing the
centre. A wild scalar strictly raises depth \(1/2\) on both
sides, so intersections between translates of the minimum
list reduce to these tame and unramified twists. Transferring
all further scalar twists to the tests proves the assertion.
\end{proof}

\begin{proposition}[The even quartic construction without a ramification bound]\label{calcs:F5.12}\label{calc:255ya}
Let \(F/\mathbf Q_2\) be finite. In the even row of
\S\ref{sec:marks}, the fixed-mark bijection and the individual
signed comparisons hold for every odd \(m\ge5\), with no
restriction on \(m/e_F\). For \(m=3\) and \(m=1\) a single
odd tame tower suffices whenever descent is needed.
\end{proposition}
\begin{proof}
Steps (1) and (2) verify the hypotheses needed in the proofs of
Proposition~\ref{prop:fixedmark} and Theorem~\ref{thm:signs}.
We give the checks at the field where each calculation is
made. A tame extension of ramification index \(r\) multiplies
both \(m\) and \(e_F\) by \(r\). Thus an enlargement can
separate two strict bounds by arbitrarily many grades, but
cannot change the sign of \(m-4e_F\).

\proofstep{1}{The two scales of the comparison}\hypertarget{proofstep:7103819}{}
Let \(m\ge5\) be odd. By Lemma~\ref{lem:ball}, the quadratic
minimum is \(2m+u\) with \(0<u<2m\) odd. For a least-break
induction write \(i\) for the inducing break, \(L=m-2i\),
\(R=u/2\) and \(\delta=2m-u\). We have
\[
  0<i\le m/3,\qquad i\le 2e_F,\qquad L\ge i,\qquad
  L\ge m/3.
\]
Here \(L\) is odd, so \(L\ge3\). For a primitive mark first
pass to its tame cubic \(J/F\). At that scale the three
inducing fields have
\[
 m'=rm,\qquad u'=ru,\qquad e_J=re_F,\qquad
 i'=L'=rm/3,\qquad r=e(J/F)\in\{1,3\}.
\]
If \(r=1\), then \(3\mid m\), so \(m\ge9\). If \(r=3\),
then \(L'=m\ge5\). In either case \(L'\ge3\) and the same
bounds hold in the primed notation. We omit primes at the
inducing scale.

For \(u<2L\) the smaller summand in
Proposition~\ref{prop:fixedP} has rank two. For \(2L<u\)
the centered restriction is an odd quartic of Swan \(N\).
Writing \(D=N/4\) and \(b=D-L\), we obtain
\[
 N=2L+u\ge4L+1\ge13,\qquad
 D=(L+R)/2,\qquad 0<b=(R-L)/2<i,\qquad L<D<2L .
\]
Indeed \(R<m=L+2i\) and \(i\le L\). The slope \(N/4\)
is nonintegral, so a scalar twist cannot lower it. The odd
quartic correspondence is available over the inducing field by
Proposition~\ref{calcs:D6.1}. In particular we do not have
to decide the odd comparison by comparing \(m\) with the
absolute ramification index. The bound \(N\ge9\) for
Propositions~\ref{calcs:D6.2} and~\ref{calcs:D6.3} is automatic.
For the scalar converse we must also have at least four
residue elements. At residue size two the comparisons in
Propositions~\ref{calcs:F1.18} and~\ref{calcs:F1.27} first
use the unramified enlargement and the companion. The
unramified quadratic lift has the sign of
Proposition~\ref{calcs:D6.3}.

\proofstep{2}{The ramification hypotheses}\hypertarget{proofstep:7106427}{}
It remains to check the arguments stated for \(m>4e_F\)
in the complementary range \(m<4e_F\). Equality is excluded
by parity. In this range every ramified quadratic \(P/F\)
satisfies
\[
 v_P(2)=2e_F>m/2>\max\{i,D/2,R/2\}
 \qquad(2L<u).
\]
In particular \(i<2e_F\). We record how the bounds enter
the proofs, retaining the other hypotheses of each calculation.

\medskip
\noindent\emph{Ordinary and mixed coefficients.}
The calculations at one inducing pair in
Lemma~\ref{calcs:F1.10} through Proposition~\ref{calcs:F1.29}
use \(L\ge i\), \(D/2<L\), \(0<b<i\) and \(v_P(2)\ge i\).
At \(u=m\) use the trace and norm calculation of
Lemma~\ref{calcs:F1.24}, which allows equality of the
two nominal heights. For two different inducing pairs,
Proposition~\ref{calcs:F2.2} compares the restrictions by
induction. For \(2L<u<m\), Lemma~\ref{calcs:F2.3}
uses \(j<2b\) and \(4b=u-2L<2i-L\le L\), giving
\(D=L+b>5j/2\). For \(m\le u\), retain the hypothesis
\(j<2b\) of Proposition~\ref{calcs:F2.5}. Since \(j\le i\le L\),
we have \(D>3j/2\). If \(j<D/2\), the first mixed probes
give precision \(D/2\), and Lemma~\ref{calcs:F2.6} uses
\eqref{eq:calculation-223} with \(D>2j\).
If \(j>D/2\), the square calculations use
\[
 2(D-j)>D/2,\qquad v_P(2)>i\ge j>D/2.
\]
Equality \(j=D/2\) is impossible since \(4D\) is odd.

For the fourth powers in Proposition~\ref{calcs:F2.7}, if
\(c\ge L\) the three surpluses in
\eqref{eq:calculation-237} satisfy
\[
 \begin{aligned}
 c+4e_F-m&\ge 2(2e_F-i),\\
 2c+2e_F-m&\ge (L-i)+(2e_F-i),\\
 4c-m&\ge 3L-2i\ge L .
 \end{aligned}
\]
They are positive. In the original range the first surplus
can vanish only at \(c=L,\ i=2e_F\), and the second would
then require \(L=i\) to vanish, contrary to the oddness
of \(m\). For the first use the trace of the increment
as in the proof following \eqref{eq:calculation-237}.
At a projective triple \(i=L\) is odd, so \(i=2e_F\)
cannot arise there.

\medskip
\noindent\emph{Auxiliary inducing breaks.}
The field changes in Proposition~\ref{calcs:F2.32},
Lemma~\ref{calcs:F3.1} and Corollary~\ref{calcs:F3.2} which
require a smaller break start with \(i_a>\delta/2\) at
each relevant mark. Thus \(m>3\delta/2\) and
\(R=m-\delta/2>\delta\). In particular the interval
\[
 \frac{\delta}{2}<k<
 \min\left\{\min_a i_a,\ 2e_F,\
                \frac{R+\delta}{4},\ \frac R2\right\}
\]
has positive length. Its last two upper bounds give
\(4k-\delta<R,\ 2k<R\) and \(m-2k>\delta/2\).
For the trace changes in Propositions~\ref{calcs:F3.16}
and~\ref{calcs:F4.2}, the strict case has \(j<i\) and
\(g=\delta-3j>0\). Use instead
\[
  j<k<\min\{i,j+g/6\}.
\]
Here too \(k<\min(m/3,2e_F)\). Under the dilations of
Lemma~\ref{calcs:F2.1} the endpoints of either interval scale
by the same positive integer. Once the length exceeds two,
the least odd integer above the lower endpoint belongs to it.
This choice is compatible with the prescribed congruence of
\(u\) modulo four, which is imposed on the dilation first.
Every nonzero quadratic digit at this grade occurs. Indeed
\(U_F^k/U_F^{k+1}\) injects into
\(F^\times/(F^{\times 2}U_F^{k+1})\). A square in \(U_F^1\)
is \((1+x)^2\) with \(x\in\mathfrak p_F\), and its first
nontrivial grade below \(2e_F\), if any, is \(2v_F(x)\).
Thus a linear functional on the grade extends over the
displayed \(\mathbf F_2\)-space. Where three digits are needed,
choose two independent functionals and their sum after residue
enlargement. In the exceptional case of
Lemma~\ref{calcs:F4.5}, \(\delta=3i\) forces \(i\) odd and
hence \(i<2e_F\). The additional condition \(i\ge5\)
is achieved by the same dilation, without changing the equality.

\medskip
\noindent\emph{Precision of the unit calculations.}
For Proposition~\ref{calcs:F2.19} we need \(R/2>1\).
At an induced mark \(R>L\ge3\), and before passage to
the cubic \(u>2m/3\) with \(u\) odd implies \(u\ge5\).
For Lemma~\ref{calcs:F3.3} and
Proposition~\ref{calcs:F3.4} impose \(2L<u<m\). Now
\[
 L<R<m/2<2e_F,\qquad
 R<m/2=(L+2i)/2\le3L/2<2L,\qquad L+2e_F>R .
\]
Also \(L<m/2\) gives \(L<2i\), hence \(m/2<2i\).
An increment of quadratic order at least \(L\)
therefore has squared principal unit congruent to one
through \(R\), since both \(2L\) and \(L+v_P(2)\) exceed \(R\).
For \(0<w\le R\), the ground quotient through weight \(w/2\)
has length \(\lfloor w/2\rfloor+1\le e_F\), and the quadratic
quotient through weight \(R\) has length
\(\lfloor R\rfloor+1\le2e_F\). These quotients have
characteristic two. The symmetric trace specialization is
the one in Proposition~\ref{calcs:F3.4} itself. It requires
the ordinary precision proved there, without a high-depth
hypothesis on the test.

\medskip
\noindent\emph{Two local identities used at smaller heights.}
The quotient \eqref{eq:calculation-151} in
Lemmas~\ref{calcs:F1.10} and~\ref{calcs:F1.21} only requires
a higher line \(\rho\) of height \(H\) and a line \(\theta\)
of height \(<H\). To see this, set
\(a=\lfloor H/2\rfloor+1\) and \(a'=\lceil H/2\rceil\).
Let \(c\) linearize \(\rho\) on \(U^a\) and let \(l\)
linearize \(\theta\) on \(U^{a'}\), with \(v(l)>v(c)\).
The latter is possible since \(2a'>\Sw\theta\).
Averaging the Tate sums over \(U^a\) leaves the cosets
\(cU^{a'}\) and \((c+l)U^{a'}\), respectively, since
\(a+a'=H+1\). At \(1+x\in U^{a'}\) the extra factor in
the summand is \(\psi(lx)\theta(1+x)^{-1}=1\).
The measures agree, so their ratio is
\(\psi(l)\theta(c+l)^{-1}\rho(1+l/c)^{-1}\).
This includes the middle digit for even \(H\). For a fixed
character use the finite logarithm in the nilpotent variable
of step (3) of Lemma~\ref{calcs:F1.21}. The truncation length
is fixed by the character height and independent of residue
degree. This also applies to the fixed norm labels of
Propositions~\ref{calcs:F1.13} and~\ref{calcs:F1.18}.
No variation by the field logarithm as in
Lemma~\ref{calcs:F1.7} is required.

For the mixed probe in Proposition~\ref{calcs:F2.5}, the
trace and norm assertion of \eqref{eq:calculation-320}
has the following direct proof. Write \(B/P\) for the
quadratic extension of break \(j\). The inducing line
of raw coefficient \(C\) has height \(H=2s-j\), where
\(s>j\) and \(2s\) is odd. On ground grades \(>s/2\),
the grades in \(B\) exceed \(H/2\). The determinant
therefore prescribes the trace
\(\operatorname{Tr}_{B/P}C+c_0\) to ordinary precision,
where \(c_0\) linearizes the quadratic character of \(B/P\).
A ground twist of height \(l<s/2\) pulls back to height
at most \(\max(l,2l-j)<H/2\). Its value in the quotient
of the two standard factors is thus its inverse value at
\(N_{B/P}C\) by induction and the preceding Tate calculation
with zero lower linearizer. On the compact side it is the
inverse value at the ordinary norm by the rank-two calculation
in step (3) of Proposition~\ref{prop:tamelabel}.
Put \(l_0=\lfloor s/2\rfloor\), \(J=(2s+1)/2\).
The norms both have valuation \(-2s\). Varying the twist
gives their ratio in \(U_P^{l_0+1}\). The differences in
trace and norm consequently satisfy
\[
 v_P(\Delta p)\ge-l_0,\qquad v_P(\Delta n)\ge-2s+l_0+1 .
\]
In the companion basis of grades \(0,-2s\) the two changes
in the last column have grades at least \(-2l_0\) and
\(-2s+2l_0+2\), respectively. Both are at least \(1-J\)
since \(s\) is a strict half-integer. They preserve the
ordinary character on grade \(J\), allowing the prescribed
representative without a cutoff \(s\ge2e_P\).

\medskip
\noindent\emph{Order of the descent arguments.}
Use Proposition~\ref{prop:tamelabel} for the quadratic labels
and Lemma~\ref{calcs:F1.30} for restriction at an inducing
pair. For the projective comparisons and the primitive
inverse in Propositions~\ref{calcs:F2.9},
\ref{calcs:F2.12}, \ref{calcs:F2.14} and~\ref{calcs:F2.17}
the above inequalities hold at the cubic scale. At an upper
mark the norm calculations in Lemma~\ref{calcs:F5.3} and
Proposition~\ref{calcs:F5.2} give the lift. The normalization
of Proposition~\ref{calcs:F5.1} then gives
Lemma~\ref{lem:marked-presentation-descent}(1).
Lemma~\ref{calcs:F2.16} uses this part and supplies the
independence required in part (2) for a nonnormal cubic.
The unramified quadratic comparison retains the genuine
quadratic mark and the unsigned quartic norm label.
These calculations with the full ordinary presentation
are independent of the bounded correspondence.

We also need the last assertion of
Proposition~\ref{calcs:F2.26} before comparing two primitive
marks. We verify it at the present scale. Work at an induced
mark in the nonsplit range, so \(i\le L<R\).
Over the unramified quadratic the two original inducing fields
coincide. The new companion differs from their common character
by the unramified quadratic of the new field. These two
families exhaust the ball of radius \(L\), by
Proposition~\ref{calcs:F3.11} with \(r_0=h=L<L+i\).
Both persist over the odd residue degrees of
Lemma~\ref{calcs:F1.30}. Use the lift just established and
choose between \(Y\) and \(Y\kappa\) by restriction to the
unramified quadratic, where \(\kappa\) defines the original
inducing field. For this choice the two fixed-field
comparisons give the whole ball over residue degrees \(2n\)
for arbitrarily large odd primes \(n\).

Apply Lemma~\ref{calcs:F2.24} with \(p=L\le\lfloor R\rfloor\).
The tensor at the centre is the induction from \(P\)
of the odd quartic in \eqref{calc:253c}. Its slope over
\(P\) is \(D=(2L+u)/4>L\ge i\), so induction gives
the single slope \((D+i)/2=(2m+u)/8\).
Its denominator is eight, forcing irreducibility by
integrality of the Swan of each constituent. The odd Swan
then excludes an unramified stabilizer and gives wild
irreducibility by the inertia argument in Step~3 below.
In the auxiliary induction of that lemma the break
\(j\) satisfies \(j<2m/5\) by \eqref{calc:243a} in the
auxiliary scale. In its notation the lines used for recovery
have height \(<r/2<m-j\). The two distances in
\eqref{eq:calculation-248} and \eqref{eq:calculation-247}
are respectively
\[
  0<2j+r-m<m,\qquad 0<2m+u-4j-r<r .
\]
For either distance \(p\) at Swan \(s_0=m\) or \(r\), use the
common ordinary group if \(p<(s_0+1)/2\). Otherwise take
\(l=\lfloor p/2\rfloor+1\). Then
\(2l+s_0-p>s_0\) and \(2l\ge(s_0+1)/2\), as required for
the normalized laws. The block \(V\) is fixed here, so its
leading class gives the norm digit and the auxiliary equality
\(r=2m-3j\) is unnecessary.
The quotient at the centre is one for both candidates since
\(T\kappa=T\). On the original companion \(\kappa\) restricts
to the unramified quadratic, and the odd Swan \(2L+u\)
changes the sign. The individual comparison there therefore
selects \(Y\). This proves the required compatibility over
a nonnormal cubic before using the exterior tests.

\smallskip
This verifies the range conditions for the local arguments.
For the fixed-mark maps use Propositions~\ref{calcs:F1.20},
\ref{calcs:F1.29} and~\ref{calcs:F2.17} in their respective ranges.
For nonsplit restriction the individual comparisons follow from
Propositions~\ref{calcs:F3.16} and~\ref{calc:255xd} when \(u<m\).
When \(u\ge m\) the order of the comparisons matters.
First use the strict case of Proposition~\ref{calcs:F4.2},
then the exterior calculation of Lemmas~\ref{calcs:F4.3}--%
\ref{calcs:F4.6} and Proposition~\ref{calcs:F4.7}.

\smallskip
\noindent\emph{The change of conductor in the upper row.}
Here the use of Lemma~\ref{calcs:F4.6} for \(m<4e_F\)
depends only on the preceding fixed-pair, restriction
and companion calculations. In particular the comparison
over a nonnormal radical first uses the new companion at
each unramified quadratic step. Its final twist is determined
at the lifted mark. Neither the exterior sign nor the
equality of inverses at different marks enters that argument.

At equality put \(c_0=\min(i,J)=\delta/3\) after realizing
the induction \(H/F\) and selecting \(L>R/2\).
If the break must be changed, the auxiliary interval above
gives \(m-2k>R/2\) by \(4k<R+\delta\).
We have \(J<2e_F\). This follows from \(i<2e_F\)
when \(J\le i\), and from \(2J-i<L\), hence
\(2J<m-i\), when \(J>i\).
For \(J\le i\) one has \(r=2m-3J\ge3c_0\).
For \(J>i\) one has \(r=2m-2J-i>m\ge3c_0\).
Thus \(q=2t=r-c_0\) gives \(t\ge c_0\), also at
\(u=m\). In that boundary case \(3c_0=m\) forces
\(i=c_0=L\) and \(J=i\), so \(t=c_0\) and \(L-R/2=i/4\).

Let \(K/F\) be a further tame extension of odd ramification
index \(n\) with these data embedded. The field \(H_K=HK\)
is ramified quadratic over \(K\), and \(H_K/H\) is tame
of index \(n\), since the wild quadratic remains nontrivial
on wild inertia. At the embedded inputs the conductors and
breaks \(m,u,i,J,L,R,w,r,q,t,c_0\) all scale by \(n\),
by tame restriction and the definitions by pair Swans.
Indeed the embedded mark is still minimizing by
\eqref{calc:249a}, since \(n(2m+u)\) is odd.
The comparison of additive characters is also compatible.
If \(\psi_F\Tr_{H/F}=\psi_H^\circ(c\,\cdot)\), choose
\(\psi_K=\psi_F\Tr_{K/F}\) and
\(\psi_{H_K}^\circ=\psi_H^\circ\Tr_{H_K/H}\).
Both are of conductor one by tameness, and transitivity gives
\[
 \psi_K\Tr_{H_K/K}=\psi_{H_K}^\circ(c\,\cdot),
 \qquad v_{H_K}(c)=nJ .
\]
Hence the two determinant shifts in the standard product
have combined order \(8nJ\) in its residual quadratic field.
This calculation uses only the rank-two formulas over
\(H_K\), with no lower bound on \(nr/e_{H_K}\).

Choose the scale with \(nu\equiv1\bmod4\) and \(nc_0\ge13\).
The jump at this scale is a fresh trace change of weight
\(nc_0-2<nJ\), below \(2e_K\) and \(nr/3\). Since
\[
 3(nc_0-2)<n\delta-2,\qquad
       2nL<nu+2<2nm ,
\]
the generic comparisons require only the strict case at
the unchanged \(nm<4e_K\). The residual distance becomes
\(nq+2\), and the probe of contact \(d_n=(nu+3)/2\)
has residual distance \(2d_n-nw=nq+3\).
In particular the two extra grades in
Lemma~\ref{calcs:F4.8} are taken through \(nt+2\).
The available bound on the displacement gain there has
second entry
\[
 (nr+1)/2-nc_0=nt-(nc_0-1)/2\ge(nc_0+1)/2>4 .
\]
The first entry is the growing mutual distance gap.
The two support estimates use \(n(R-w)>0,\ nw>0\).
At the additional scale of two ramified cubics the same
formulas apply with \(9n\), with fresh probes and
\(9nm<4e_{K_9}\). In particular the probe distance is
\(9nq+3\), whereas the original extra character through
\(nt\) lifts through \(9nt\).

At zero the changed label may change the least self-twist.
Use Proposition~\ref{calcs:F4.7} separately at each input,
so that the exterior sign cancels at equal Swan.
Proposition~\ref{calcs:F4.9} first compares all minimizing
values. Proposition~\ref{calcs:F4.10} then compares their
product using the recovered exterior action. These two
comparisons identify the remaining sign. For split restriction use
\eqref{calc:305k}, Proposition~\ref{calc:255bf} and the comparisons
\eqref{calc:290a} and~\eqref{calc:300f}. These arguments use no
descent from a larger minimum to \(m=1,3\).

At \(m\ge5\), two Weil inputs with the same compact image
have the same minimizing tests by \eqref{eq:ball}. Choose
one such test and the same ordinary presentation for both.
The individual factors and conductors give the hypotheses
of Proposition~\ref{prop:glue-choices} by multiplicativity.
It gives independence and injectivity, and the fixed-mark
inverse gives surjectivity. The correspondence commutes
with automorphisms preserving the additive character.
Conjugating all the tests preserves the factor identities,
so Lemma~\ref{lem:loc-converse} identifies the compact images.
This applies in particular over a Galois tower with trace
additive character.

\proofstep{3}{Descent at the two small minima}\hypertarget{proofstep:7111841}{}
For \(m=3\) and \(u<m\) the only possibility is \(u=1\),
and \(2u<m\) gives Proposition~\ref{calcs:E3.31}.
For \(m=3\) and \(u\ge m\) choose \(K/F\) by
Lemma~\ref{lem:odd-large-tower} with \(rm\ge5\) and
\(n=[K:F]\) prime to \(q^2-1\). Fix a minimizing ground
test, its full presentation and the centre \(\omega\).
On the Weil side restriction preserves wild irreducibility
and multiplies the pair Swan by \(r\). Thus the lifted test
is minimizing by \eqref{calc:249a}, since \(r(2m+u)\)
is odd. Conversely the same scaling recovers the ground
pair Swan after extension of an invariant parameter.
For this converse, a smaller scalar twist downstairs would
still be smaller upstairs. A quadratic test of smaller pair
Swan would likewise give one upstairs. Indeed an irreducible
quadratic remains irreducible on restriction to \(W_K\).
At either cyclic step of odd degree, a reducible restriction
would have a single orbit of characters of size dividing
both two and the degree, hence would be scalar. A scalar
subgroup and a lift of one cyclic generator have a common
eigenline, contradicting irreducibility.

The correspondence upstairs identifies the invariant classes
at this mark by the equivariance just proved. On the compact
side Proposition~\ref{calcs:F5.2} gives the power identities
and Lemma~\ref{lem:marked-presentation-descent}(1) identifies
the invariant classes with the ground classes. For
\(j=(u+1)/2\) and \(j_K=(ru+1)/2\) the grade comparison is
\[
 r(1-j)-(1-j_K)=(r-1)/2,\qquad
 -rj-(1-j_K)=-(r+1)/2.
\]
Thus exactly the integral grades at least \(1-j\) lift
to grades at least \(1-j_K\).

On the Weil side first extend over the cyclic inertia
quotient to the maximal unramified subextension. As in the
cyclic step of Lemma~\ref{calcs:F4.6}, for a lift \(t\)
of a generator of a quotient of order \(a\), rescale the
intertwiner \(A\) of the invariant representation \(\rho\)
so that \(A^a=\rho(t^a)\). The extensions differ by quotient
characters. The desired determinant restricts to the given one,
and fourth powering is bijective on the odd character group,
so exactly one extension has that determinant. Its uniqueness
makes it invariant under the remaining cyclic quotient.
The same argument over that quotient gives a unique ground
extension of determinant \(\omega\). We check the wild restriction directly
on the irreducible rank-four source upstairs. An unramified
self-twist of uniformizer value \(z\) gives
\[
 z^4=1,\qquad z^{r(2m+u)}=1 .
\]
The first equality is the determinant. The second is
unramified variation at the lifted mark with the trace
additive character, of conductor one. Its exponent is
odd, so \(z=1\). This argument uses only the Swan of
the tensor with the mark.

For clarity, for any irreducible Weil representation of
two-power dimension here with trivial unramified stabilizer,
choose a Frobenius lift \(\Phi\). Some power of \(\Phi\)
centralizes the finite inertia image and commutes with
\(\Phi\), hence is scalar. Conjugation by \(\Phi\) on
the inertia endomorphisms therefore has finite order.
An eigenvector of eigenvalue different from one would
intertwine the representation with a nontrivial unramified
twist. The fixed space consists of scalars, so the inertia
restriction is irreducible. In the finite inertia image
the quotient by wild inertia is cyclic of odd order.
The orbit length of a wild constituent divides both
that order and the dimension, so is one. Its multiplicity
is one as well, since an invariant constituent extends
over a cyclic quotient by rescaling an intertwiner, and
all irreducibles of the quotient are one-dimensional.
Thus the source upstairs is wild-irreducible. The same
holds for its ground extension since tame restriction
leaves wild inertia unchanged.

The two descents therefore give a bijection at the chosen
mark. To check the conductor hypothesis of
Lemma~\ref{lem:one-tower}, vary any ground test by an
unramified unitary character of uniformizer value \(z\).
On restriction its value at \(\varpi_K\) is \(z^f\), where
\(f=n/r\). With conductor-one additive characters and unequal
ranks the exponents in this variation are the pair Swans,
with the same sign on both sides. Thus the compact power
identity gives
\[
 f S(\Pi_K,Q_K)=n S(\Pi,Q)
\]
for each scalar or quadratic test \(Q\) and its lift \(Q_K\).
Tame restriction gives the same identity arithmetically,
so the comparison upstairs gives equality of ground
conductors. The source has irreducible wild restriction
on the Weil side. On the compact side an unramified
self-twist has order dividing four by the centre and
dividing \(2m+u\) by the same variation at the mark, hence
is trivial. With the common centre and the test centre
normalized at the uniformizer, Lemma~\ref{lem:one-tower}
now descends all the individual factors. The conductor
identities undo the normalization.
To remove the mark at \(m=3\), compare two inputs with the
same compact output. The individual identities at the original
marks give identical pair-conductor functions, by varying the dual
test through unramified unitary twists as above. Hence both inputs
have the same \(u\) and the same minimizing tests. In particular
the case \(u=1\) cannot overlap \(u\ge3\) and is already covered by
Proposition~\ref{calcs:E3.31}. In the latter range fix one common
test, its ordinary presentation and one tower as above. This is
permitted by Lemma~\ref{lem:marked-presentation-descent}(1), since
\(n\) is prime to \(q^2-1\), and both centres are prescribed by the
output. For either input the new output has the old factors and
centre, so Lemmas~\ref{rev-all-normalizations}
and~\ref{lem:loc-converse} identify it with the same compact
representation. The inverse at this one mark now recovers both
inputs. This verifies the common choice in
Proposition~\ref{prop:glue-choices} before removing the mark.

For \(m=1\) use Proposition~\ref{calcs:F5.11}. Its only even
quartic input from larger minima is the case \(m'=r\ge5\)
just verified. The period-four normal form supplies the ground
classes directly.
\end{proof}

\subsection{Completion at the two small minima}\label{finish:thm:medge}

\begin{proof}[Proof of Theorem~\ref{thm:medge}]
For $m=3$ apply step (3) of Proposition~\ref{calcs:F5.12}.
For $m=1$ the two-sided assertion is
Proposition~\ref{calcs:F5.11}. The distinction between the
two descents is at the ground mark. For $m=3$ the fixed
presentation descends with its full field character. For $m=1$
the matched factor $-C$ fixes the valuation choice, and
$C^4$ supplies the missing nonzero argument in the residue
trace pairing, even when $q=2$. Equation~\eqref{eq:calculation-324}
checks compatibility with the lifted character. Restoring
the normalizing twists gives the stated determinant and
signed comparisons.
\end{proof}

\part{The full correspondence}\label{part:assembly}

\chapter{Pair factors and lower-rank comparisons}\label{ch:lower-ranks}

The extension to arbitrary Langlands quotients involves pairs of
supercuspidal constituents. In particular a partition $3+1$ of
four requires a cubic constituent to be compared with a quadratic
test. We treat this pair first, then collect the comparisons for
all lower ranks in Theorem~\ref{thm:constituents}.

\section{Local factors of cubic by quadratic pairs}\runningguide{Part \thepart\quad\S\thesection\qquad Local factors of cubic by quadratic pairs}
\label{sec:cubic-quadratic-factors}

In this section we resume the characteristic-two notation.
Section~\ref{sec:constituents} gives the common statement and
the comparison in the other characteristics.

A cubic supercuspidal constituent occurs in rank four in a $3+1$
Langlands partition. Its character twists enter the rank-one tests;
quadratic tests require the cubic-by-quadratic local factors proved
in this section. Theorem~\ref{thm:local-cubic-quadratic-pairs} supplies
this input to the extension in Proposition~\ref{rev-segments}.

The calculations use the contragredient of the cubic source.
Lemma~\ref{rev-all-normalizations} converts this convention to the
product convention of \eqref{eq:matching-relation}. For unramified
inducing data, that conversion inverts the interior characters and
preserves their rectifiers, since $\nu_d^2=1$.

\subsection{Cubic parameters, conductors and tame cubic sources}

\subsubsection{Character twists and the pair conductor}

\begin{lemma}[Cubic character twists in residue characteristic two]
\label{lem:cubic-standard-input}
Let \(F\) have residue characteristic two. There is a unique bijection
between irreducible cubic Weil representations and supercuspidal
representations of \(\GL_3(F)\) preserving the determinant and
the standard local factors of every character twist. This bijection
commutes with character twists and contragredients.
\end{lemma}
\begin{proof}
As \(3\) is prime to the residue characteristic, induction from
admissible pairs parametrizes all the irreducible cubic Weil
representations. The simple-type classification gives the corresponding
parametrization of supercuspidal representations
\cite[Proposition~2.2, Theorem~2.3 and Appendix~A.3]{BH05}.
The inducing field is either
unramified or totally tamely ramified.

Henniart's result assumes only that the residue characteristic differs from three \cite[\S5.23 and Appendix~5]{Hen83}. This includes
$F=k((T))$ in characteristic two.

For a totally ramified inducing field \(E\), put
\(\Delta_{E/F}=\det\Ind_{W_E}^{W_F}1\). Its inertia acts on the three
embeddings by even permutations. Frobenius acts on their cyclic order
by multiplication by \(q\), up to translation, so
\(\Delta_{E/F}(T)=(\frac{q}{3})\). Henniart's calculation
\cite[\S\S5.23--5.24 and Appendix~5]{Hen83}
pairs the type \(\pi(c,\theta)\) with
\(\Delta_{E/F}\otimes\Ind_{W_E}^{W_F}\theta\).
In \S A.5.2 the Godement--Jacquet sum of each character twist and
the Tate sum for the norm-pulled twist have the same
stationary character value. Sections A.5.3--A.5.5 compare the
remaining Gauss factors for the cyclic and noncyclic extensions,
including the quadratic sign in the noncyclic case. The equality
of conductors in \S A.5.1 gives equality for every \(s\).
Multiplying both sides by a character accounts for types outside
the twist-minimal range. The restriction of the type to the centre
is \(\theta|_{F^\times}\), which equals the determinant of the stated
parameter because \(\Delta_{E/F}^2=1\) and the rank is odd.

For the unramified cubic \(E/F\) the permutation determinant
is trivial and the induction constant is one by the unramified
Tate formula. We give the local calculation for G\'erardin's
series \cite{Ger79}, using the compact model of
\cite[Appendix~4]{Hen83}. Write \(k=k_F\), \(k_3=k_E\),
\(q=|k|\), \(\sigma\) for Frobenius in \(E/F\), and \(\varpi\)
for a ground uniformizer. Take \(\psi_F\) of conductor ideal
\(\pp_F\), with residue character \(\Psi\), and
\(\psi_E=\psi_F\circ\Tr_{E/F}\).
After a norm twist take the regular character \(\theta\)
of \(E^\times\) of minimal Swan \(r\). For \(r>0\) its
ordinary coefficient \(\beta\) has regular leading residue,
since a ground leading digit could be cancelled by a norm
twist. Thus the leading residue still has degree three after
addition of a ground digit. For \(r=0\) set \(\beta=0\).

\smallskip
\noindent\emph{The type.}
Put \(\mathfrak A=\End_{\OO_F}(\OO_E)\) and
\(K^i=1+\varpi^i\mathfrak A\) for \(i>0\).
For \(r=0\) extend the inflated Green cuspidal of label
\(\bar\theta\) by \(\theta\) on the centre. For \(r>0\)
put \(a=\lceil r/2\rceil\) and \(J=E^\times K^a\).
At odd \(r\) take the character given by \(\theta\) on the
field and the ordinary law of \(\beta\) on \(K^a\).
At \(r=2a\) use the direct sum
\[
 \mathfrak A=\OO_E\oplus\OO_E\sigma\oplus\OO_E\sigma^2
\]
obtained by reduction and independence of field automorphisms.
The last two summands have matrix trace zero, as is seen after
splitting \(E\). Take the character of
\[
 J'=E^\times K^{a+1}\{1+\varpi^a z\sigma:z\in\OO_E\}
\]
given respectively by \(\theta\), the ordinary law and one.
Indeed \(E^\times\) preserves the indicated sets of digits
and preserves the ordinary character. Multiplying two
\(\sigma\)-digits contributes in degree \(2a\) a
\(\sigma^2\)-term of trace zero against \(\beta\), and
\(3a>2a\). The field and ordinary laws agree on the
intersection. Induce this character to \(J\). On the two
off-diagonal middle summands the commutator pairing is perfect:
for \(v=\overline{\varpi^{2a}\beta}\), its residue form is
\[
 (z,w)\longmapsto
 \Tr_{k_3/k}((v-\sigma(v))z\sigma(w)).
\]
Thus the induction gives the irreducible Heisenberg type on
\(K^a\), of dimension \(q^3\). In the coset basis
\(1+\varpi^a[w]\sigma^2\) with Teichm\"uller lifts,
the residue units after removal of \(\theta\) act by permutation
and have determinant one by odd order. This normalization is
unique since \((q^3,q^3-1)=1\). It is precisely the
determinant normalization of \cite[\S2.3]{BH05} on the
residue group. On a regular residue unit only the zero
coset is fixed, so the trace is the field label itself. Principal field units act by
\(\theta\): their conjugation changes such representatives by
digits of order at least \(a+1\) in the trace-zero summand,
modulo grade \(2a+1\).

In all cases write \(\Lambda\) for the inducing type and
\(\pi_\theta\) for its compact induction. Its centre acts by
\(\theta|_{F^\times}\). The displayed constructions respect
all twists retaining minimal level: on the extra digits this
uses \(\det(1+\varpi^a z\sigma)=1+\varpi^{3a}N_{E/F}z\).
Thus defining the other labels by twisting is unambiguous.
This is the extension of the simple character with the
specified tame and uniformizer labels: at even positive level
any other extension of the same Heisenberg representation
differs by a character of \(J/K^a\), by Schur's lemma.

\smallskip
\noindent\emph{Positive final level.}
For a scalar \(\chi\) put \(\chi_E=\chi\circ N_{E/F}\),
\(h=\max(r,\Sw\chi)>0\), and \(B=\beta+y\), with \(y\)
an ordinary coefficient of \(\chi\), zero at tame level.
Then \(v_E(B)=-h\), including equality of positive levels
by regularity. Put \(b=\lfloor h/2\rfloor+1\) and
\(b'=h+1-b\). Use the normalized trace coefficient of
\(\Lambda_\chi=\Lambda(\chi\circ\det)\), extended by zero,
and the test \(\psi_F(-\tr(B(g-1)))\) on \(K^b\), zero elsewhere.
Indeed all nonlinear determinant terms there have order
\(\ge2b>h\). The Fourier support is \(BK^{b'}\).
Dividing the dual Godement--Jacquet integral by the original,
as in \eqref{eq:calculation-3}, gives
\[
 q^{9(1/2-b)+3h(2-s)}
 \sum_{u\in K^{b'}/K^b}
 \psi_F(\tr(Bu))
 \frac{\tr\Lambda_\chi((Bu)^{-1})}{\dim\Lambda}.
\]
Here the additive volume is \(q^{9(1/2-b)}\) and
\(|\det B|=q^{3h}\). The Tate expression for
\(\theta\chi_E\) has exponent \(3(1/2-b)+3h(1-s)\),
field units in place of matrix units and the inverse field
character in place of the normalized trace. At odd \(h\)
both sums have one term and the exponents agree. For
\(h=r\) use the odd-level character, and for \(h>r\) use
\(B\in F^\times U_E^1\).

For even \(h\) write \(a=h/2\) in what follows. The matrix
sum must be \(q^3\) times the field sum. If \(h=r\), expand the induced trace as the
average over the \(q^3\) cosets of \(J'\), extending the
inducing character by zero. Each conjugation permutes the
classes of \(BK^a\) modulo \(K^{a+1}\) and preserves the
additive trace factor. The combined summand is independent
of representatives by ordinary cancellation. Thus only the
sum for \(J'\) is needed. Factor its representatives as
\[
 B(1+\varpi^a x)(1+\varpi^a z\sigma),\qquad x,z\bmod\pp_E .
\]
The \(z\)-digit affects neither the trace nor the character,
giving exactly \(q^3\).

If \(h=2a>r\), the untwisted type is ordinary on \(K^a\)
and scalar on \(B\). Its ordinary character cancels the
\(\beta\)-part of the Fourier phase there. Write
\(u=1+\varpi^a(x+z\sigma+w\sigma^2)\). Then
\[
 \frac{\det u}{N_{E/F}(1+\varpi^a x)}
 \equiv 1-\varpi^{2a}\Tr_{E/F}(z\sigma(w))
 \pmod{\pp_F^{2a+1}}.
\]
Indeed the two semilinear terms are opposite three-cycles in a
splitting basis, so only their mixed products contribute to
the second coefficient. By orthogonality in \(z,w\), the
inverse determinant character contributes a factor \(q^3\)
since \(\varpi^{2a}y\) is a unit. What remains is exactly
the field sum, also when \(r=0\).

\smallskip
\noindent\emph{Depth zero.}
Absorb a tame twist in the label. With test
\(\mathbf1_{K^1}\) the dual is supported on integral matrices.
For singular reduction choose a nonzero proper subspace
containing its image and average on the left over the lifted
unipotent radical of the stabilizer. This fixes the Fourier
phase and gives zero by finite cuspidality.
For the finite representation \(\rho\) of dimension
\(D=(q-1)(q^2-1)\) we therefore obtain
\[
 \frac{q^{-9/2}}{D}
 \sum_{g\in\GL_3(k)}\tr\rho(g^{-1})\Psi(\tr g).
\]
By Green's formula \cite{Green55} the regular elliptic classes
have size \(q^3D\) and character the sum of the three conjugate
labels. The only other contributions are scalars times
unipotents. After removing the scalar label the character
values on partitions \((1,1,1),(2,1),(3)\) are
\(D,1-q,1\), and the class sizes are
\[
 1,\qquad (q^3-1)(q^2-1)/(q-1),\qquad q(q^2-1)(q^3-1).
\]
Their weighted sum is again \(q^3D\). This gives precisely
the Tate sum with multiplier \(q^{-3/2}\).

Consequently
\[
 \eps(s,\pi_\theta\chi,\psi_F)
   =\eps(s,\theta\chi_E,\psi_E)
\]
for every twist. The determinant and additive-character laws
restore every \(\psi_F\). Both standard Euler factors are one.
The type parametrizations above give bijectivity. Local converse in
rank three gives uniqueness. The twisting identity and the
contragredient functional equation give the two covariance assertions
by rank-three local converse uniqueness.
\end{proof}

The next conductor calculation, the depth-zero formula and the
comparison for \(h>2t\) will also be used in \S\ref{app:A4}.
In these three results \(F\) may be any nonarchimedean local field.
We assume the standard, character-twist and central-character
compatibilities in ranks two and three.

\begin{proposition}[Conductors of cubic and quadratic pairs]
\label{prop:cubic-quadratic-conductors}\label{calcs:A4.1}
Let \(C,T\) be irreducible Weil parameters of ranks three and two,
and write \(\pi_C,\pi_T\) for the matched supercuspidals. Put
\(b=\det C/\det T\), \(C_0=C b^{-1}\), \(T_0=T b^{-1}\).
With \(d=\max\{d(C_0),d(T_0)\}\), where \(d\) denotes depth,
\begin{equation}\label{calc:299a}
\begin{aligned}
 L(s,C\otimes T^\vee)&=L(s,\pi_C\times\pi_T^\vee)=1,\\
 a(C\otimes T^\vee)&=a(\pi_C\times\pi_T^\vee)=6(1+d).
\end{aligned}
\end{equation}
The same assertions hold for the dual pair. In residue characteristic two
one may instead compute \(d\) after any common twist making the cubic
determinant tame. In either normalization it suffices to compare the
individual epsilon values at \(s=1/2\) for one nontrivial additive character.
\end{proposition}
\begin{proof}
The common twist preserves the pair and gives
\(\det C_0=\det T_0\), since the ranks differ by one.
If the restrictions to inertia or to a positive upper ramification
group share a constituent, its dimension times its orbit size divides
both three and two by Clifford theory. Thus both restrictions are
scalar, with the same character \(\alpha\). The determinant identity
gives \(\alpha^3=\alpha^2\), so both restrictions are trivial.
This is impossible on inertia. On positive groups the fixed space
of the tensor therefore jumps from zero to dimension six as soon as
both factors become trivial. The Swan integral gives \(6d\), including
zero when both factors are tame.

For the linear group the Euler assertions follow from the unequal ranks.
Write \(\Theta_3,\Theta_2\) for the endo-classes after the twist.
By standard compatibility and Lemma~\ref{calcs:B1.8} their normalized
levels are the two depths. Indeed the normalized level of a positive
simple stratum is read off from its invertible leading grade by the
Godement--Jacquet argument of that lemma. We claim their distance
\(\mathbb A(\Theta_3,\Theta_2)\) is \(d\). This follows at unequal
levels and at level zero from \S\ref{sec:normal}.

Suppose both levels are \(d>0\). The denominators divide the
respective ranks, so \(d\) is integral. Choose simple characters
with parameters \(\beta_j\) in the two types and transfer them to
a common hereditary order \(\frA\) of period \(e\), as in
\S\ref{sec:normal}. Put \(m=ed\), \(\frP=\operatorname{rad}\frA\).
The distance is at most \(d\) by triviality above grade \(m\).
If it were smaller, the restrictions to
\(H^m=1+\frP^m=1+\varpi_F^d\frA\) would intertwine.
Put \(B_j=\varpi_F^d\beta_j\). For an intertwiner \(g\) the
trace character of \(B_3-gB_2g^{-1}\) is then trivial on
\(\frA\cap g\frA g^{-1}\). The annihilator of \(\frA\)
for conductor ideal \(\pp_F\) is \(\frP\), by the block
description of the chain order. Taking the annihilator of
the intersection gives
\[
 B_3g-gB_2\in\frP g+g\frP.
\]
Choose \(a\) with \(g\in\frP^a\setminus\frP^{a+1}\).
On at least one lattice quotient the degree-\(a\) map of
\(g\) is nonzero and intertwines the two degree-zero actions.

On every lattice quotient the image of each unit acts through
the residue field of \(F[\beta_j]\). Its minimal polynomial is
therefore irreducible of degree dividing \([F[\beta_j]:F]\),
which divides the original rank \(j\). The two polynomials
coincide, since otherwise B\'ezout's identity would kill this
nonzero map. The common polynomial
has degree one. Hence both units reduce to the same scalar
\(c\ne0\), also in the original types. On
\(1+\varpi_F^d x\), \(x\in\OO_F\), the original central characters
after twisting are consequently
\(\bar\psi_F(3c\bar x)\) and \(\bar\psi_F(2c\bar x)\), where
\(\bar\psi_F\) is the induced nontrivial residue character.
Their equality forces \(c=0\), a contradiction.
The distance is therefore \(d\), and the first row of the
volume calculation in \S\ref{sec:normal} gives pair Swan \(6d\).

Finally \(d\) is the minimum of the larger depth over all common
twists. Indeed if \(\nu\) lowered this maximum, then
\(\nu=\det(C_0\nu)/\det(T_0\nu)\) would have depth below \(d\)
and so could not lower a factor of depth \(d\).
In residue characteristic two,
cubing is an automorphism on the characters of the principal units.
Choose a twist making the cubic determinant tame. A character lowering
the resulting positive cubic depth \(h_3\) would have depth \(h_3\),
as would its cube, contradicting the determinant bound. If the
quadratic depth \(h_2\) exceeds \(h_3\), any twist lowering \(h_2\)
raises the cubic depth to \(h_2\). Thus \(\max(h_3,h_2)=d\).
The proof applies equally to duals. The conductor identities and
determinant covariance give the last assertion by
Lemma~\ref{rev-all-normalizations}.
\end{proof}

\begin{remark}
In this application the local calculation after
Lemma~\ref{lem:direct-jpss} has \(d=1\) and no Euler quotient.
With volume one on each radical lattice the absolute scalar
of the composite is \(q^{-6(1+d_{\max})}\), where
\(d_{\max}\) denotes the larger normalized level after the
common twist. The argument applies in either characteristic.
\end{remark}

For the \(3+1\) Langlands partition, Proposition~\ref{prop:cubic-quadratic-conductors}
reduces the cubic by quadratic comparison to the central epsilon factor.
After the common twist in that proposition, write \(h_3,h_2\) for the resulting cubic and quadratic breaks.
Remark~\ref{tab:cubic-quadratic-breaks} gives the cases of
Theorem~\ref{thm:local-cubic-quadratic-pairs}.

\begin{remark}[Cubic--quadratic tests by their breaks]
\label{tab:cubic-quadratic-breaks}
After making the cubic central character tame, retain the breaks
\(h_3,h_2\) above. If \(h_3=0\),
Proposition~\ref{prop:local-depthzero-cubic-quadratic} treats a tame
quadratic test and Corollary~\ref{cor:tame-cubic-positive-quadratic}
treats positive quadratic break.
If \(0\le h_2<h_3\), use
Corollary~\ref{cor:lower-quadratic-cubic-all} for a totally ramified
cubic inducing field and
Corollary~\ref{cor:lower-quadratic-unramified-cubic} for an
unramified cubic inducing field.

Suppose \(0<h_2=h_3\). A common twist removes a scalar leading
quadratic digit, lowering \(h_2\) while preserving \(h_3\);
Corollary~\ref{cor:lower-quadratic-unramified-cubic} then applies.
With regular leading residues both inducing fields are unramified.
Propositions~\ref{prop:unramified-cubic-quadratic-unequal}
and~\ref{prop:unramified-cubic-quadratic-even} give the central
phase at odd and even common break, respectively.

If \(0<h_3<h_2\), an integral quadratic break, including a scalar
leading digit, is covered by
Corollary~\ref{cor:higher-integral-cubic-quadratic}. A nonintegral
half-integer break gives a minimal ramified test and is covered by
Proposition~\ref{prop:higher-ramified-quadratic-cubic}.
\end{remark}

\subsubsection{Quadratic tests of a tame cubic representation}

\begin{proposition}[Depth-zero cubic and quadratic pairs]
\label{prop:local-depthzero-cubic-quadratic}\label{calcs:A4.2}\label{calcs:A4.4}
Suppose a common twist of \(C,T\) gives depth-zero inputs with regular
residue characters \(\alpha,\beta\) of degrees three and two, respectively.
Take \(\psi\) of conductor ideal \(\pp_F\) inducing \(\Psi\) on \(k\).
Put
\begin{equation}\label{calc:302a}
 G(\alpha,\beta)=\sum_{v\in k_6^\times}
  \alpha(N_{6/3}v)^{-1}\beta(N_{6/2}v)\Psi(\Tr_{k_6/k}v).
\end{equation}
The common epsilon factor is independent of \(s\) and of the uniformizer
labels. Its centred value is
\begin{equation}\label{calc:302c}
 w_F(C\otimes T^\vee)=w_F(\pi_C\times\pi_T^\vee)=-q^{-3}G(\alpha,\beta).
\end{equation}
For the product of two depth-zero inputs without the dual, replace
\(\beta\) by \(\beta^{-1}\) in this formula.
\end{proposition}
\begin{proof}
In Proposition~\ref{calc:255ye} take \(n=3\), \(g=1\), \(h=6\).
The quadratic label there is taken before duality. With \(b=\beta(-1)\)
the finite factor is \(-b^3q^{-3}G(\alpha,\beta)\), and passage to the
local integral contributes another \(b^3\). Their product has the
displayed sign since \(b^6=1\). On the Weil side the two Frobenius
orbits have coprime lengths. Their product gives one induction from
\(F_6\), with nontrivial residue character
\((\alpha\circ N_{6/3})(\beta\circ N_{6/2})^{-1}\).
The sign is that of the six-cycle. The tame Tate sum at the chosen
additive conductor is \(q^{-3}G(\alpha,\beta)\), independently of
the unramified extensions of the labels. Now use \eqref{calc:299a}.
\end{proof}

\begin{corollary}[Positive-depth quadratic tests against a tame cubic]
\label{cor:tame-cubic-positive-quadratic}
Suppose that $\Sigma=\rec_{3,F}(\pi)$ is tame and that $\pi$ is
supercuspidal. For every quadratic supercuspidal $\tau$ of positive
break, the local factors of $\pi^\vee\times\tau$ and
$\Sigma^\vee\otimes\rec_{2,F}(\tau)$ agree. The conclusion also
holds after a simultaneous scalar twist of $\pi$ and $\tau$.
\end{corollary}

\begin{proof}
It suffices to exhibit the seeds in the proof of
Proposition~\ref{rev-unr-deep} at congruence level $N=1$. The
rank-three standard conductor identity gives depth zero for $\pi$.
Its inducing representation on $F^\times\GL_3(\OO_F)$ restricts to
the inflation of a finite cuspidal representation $\kappa$.
Take a finite Whittaker functional for the reduction of $\psi_F$ and
choose a vector on which it takes the value one. The Whittaker
function induced from this vector is fixed by $1+TM_3(\OO_F)$
and has value one at the identity. Applying the preceding finite Whittaker-vector choice to $\pi^\vee$ gives the required $\mathsf K_1^{(3)}$-fixed vector.

The induced generic representation $\pi^\vee\boxplus1$ has such
a seed in rank four. In the parabolic induction use a section
supported on $Pw\mathsf K_1^{(4)}$, where $w$ interchanges the two blocks
and $\mathsf K_1^{(4)}=1+TM_4(\OO_F)$. Prescribe the preceding vector at
$w$. This is well-defined because the Levi part of
$P\cap w\mathsf K_1^{(4)}w^{-1}$ fixes it. In the induced Whittaker integral
the off-block unipotent variable belongs precisely to its level-one
subgroup on this support: for $wu\in Pw\mathsf K_1^{(4)}$, reduction of the
block Gauss decomposition forces that coordinate into $TM_{1,3}(\OO_F)$
in the swapped model. On this subgroup its additive character is
trivial and the inducing Whittaker function takes value one. Thus the
value at the identity is a nonzero volume and can be normalized to
one. For the principal-series reference, take the Borel-induced section supported on \(Bw_0\mathsf K_1^{(4)}\), where \(w_0\) is the long Weyl element. Its four tame inducing characters make the resulting seed \(\mathsf K_1^{(4)}\)-fixed.

Average both seeds over $N_4(\OO_F)$ against the inverse generic
character. The averaging preserves $\mathsf K_1^{(4)}$-invariance and the value
at the identity, by left Whittaker equivariance. The two
functions coincide on $C\GL_4(\OO_F)C^{-1}$ for any diagonal
$C=\diag(T^{c_1},\ldots,T^{c_4})$ with
$c_4>\max\{c_1,c_2,c_3\}$. To see this, let $y$ belong to that
group. Its determinant is a unit and its last row is integral,
with its first three entries in $T\OO_F$. In the Iwasawa
decomposition $y=u\diag(T^{d_1},\ldots,T^{d_4}){\varkappa}$,
${\varkappa}\in\GL_4(\OO_F)$, nonvanishing of either seed forces
$d_i\ge d_{i+1}$ for $1\le i<4$, by the left generic character
and the right level-one simple-root subgroups. The last row gives
$d_4\ge0$. Since $\sum_i d_i=0$, all $d_i$ must be zero.
In this case the last row of $\bar {\varkappa}$ is $(0,0,0,r)$ with $r\ne0$.

The restrictions of the two seeds to $\GL_4(\OO_F)$ descend to
functions on $\GL_4(k)$ equivariant on both sides for the same
generic unipotent character. For any such function its values on
the mirabolic are determined by its value at one. Indeed, for
$\diag(h,1)$ compare its left and right translations
by the last-column unipotent radical. Nonvanishing forces the last
row of $h$ to be the last standard row. Induction in the smaller
mirabolic then forces the matrix to be upper unipotent, where its
value is prescribed. Removing a scalar lift of $r$ from ${\varkappa}$,
we thus get equal values from the common central character and the
normalization at one. The common left unipotent factor $u$ gives the
assertion on $y$.

For integral break $h\ge1$ the proof of
Proposition~\ref{rev-unr-deep} now applies since
$\lceil h/2\rceil\ge1$.

For a half-integral break $h=a-1/2$ write $\ell=\lceil a/2\rceil$.
The conductor from Proposition~\ref{prop:cubic-quadratic-conductors},
with the standard conductor of $\tau$ added, is $8a+4$ for the
padded source. The reference has the same conductor. The level-one
additive character gives exponent $8a-4$. This equals the combined
exponent of the additive-character change and
\eqref{rev-unr-integral-transport}. Since the original integral
\eqref{rev-unr-original} is constant in $s$, the scaled dual integral
$J_s(W^\circ)$ is constant for each source. Comparison of Laurent
coefficients therefore permits its restriction to $v_F(\det g)=0$.

We use the nilpotent companion and notation $D,P',S$ of the proof
of Proposition~\ref{rev-unr-deep}. After removing the column by
Lemma~\ref{rev-unr-column}, the test vector has support in
$N_2 E^\times \mathsf K_\ell^{(2)}$, as proved there in the stability
argument. Write $g=M_e k$ on the left quotient. On the retained
shell $e$ is a unit, so $g\in\GL_2(\OO_F)$. For each element
$t$ in the ordinary and upper projectors one has
$t\in \mathsf K_\ell^{(4)}$, hence $StS^{-1}\in\GL_4(\OO_F)$ even for
$\ell=1$. Set $B'=P'S^{-1}$. By the change of variables defining
the scaled vector, the source seed is evaluated at
\[
 (D B')\,\bigl[P(g)S t S^{-1}\bigr]\,(D B')^{-1},
 \qquad P(g)=\begin{pmatrix}0&I_2\\g&0\end{pmatrix}.
\]
The matrix in brackets is integral and invertible. The monomial
basis change $P'$ reduces to the identity, because
$g_X(Z)=Z^2+pZ+n$ with $p,n\in T\OO_F$. Consequently
$S B'=SP'S^{-1}$ is integral and unimodular. We may apply the
preceding equality of seed values with
\[
 C=DS^{-1}=\diag(1,T^a,T^{2a-1},T^{3a-1}).
\]
Its last exponent is strictly largest for every $a\ge1$. The
projector characters, the test values and the measures are the same
for both sources. Their scaled dual integrals agree.

Cancel the factor belonging to the trivial inducing character by
multiplicativity. For the arithmetic comparison use
\cite[Theorem~4.6]{DeligneHenniart} with
$\Sigma^\vee-\det(\Sigma^\vee)-2\mathbf1$. This virtual
representation has rank zero, trivial determinant and is tame,
so any positive break of the quadratic parameter suffices.
The rank-two character-twist identity identifies the two resulting
products. Simultaneous twists leave both pairs unchanged.
\end{proof}

\subsection{Lower quadratic breaks and common integral breaks}

\subsubsection{Tests below a totally ramified cubic break}

\begin{proposition}[A cubic break greater than twice the quadratic break]
\label{prop:local-positive-cubic-tame-quadratic}\label{calcs:A4.3}
Over any nonarchimedean local field let \(\pi\) be a scalar-minimal cubic supercuspidal of positive break
\(h\) and \(\tau\) a quadratic supercuspidal of break \(t\).
If \(h>2t\), then
\begin{equation}\label{calc:302b}
 \eps(s,\pi\times\tau,\psi)
 =\eps(s,\pi,\psi)\,
  \eps(s,\pi\otimes(\omega_\tau\circ\det),\psi).
\end{equation}
The same product computes the arithmetic tensor epsilon factor. In
particular the equality holds for every depth-zero quadratic test.
\end{proposition}
\begin{proof}
Take unitary data and normalize \(\psi\) to have conductor
\(\varpi \OO_F\). Let \(E=F[\beta]\) be the cubic field of a
minimal simple stratum of \(\pi\). Put \(e=e(E/F)\),
\(r=-v_E(\beta)=eh\), and \(\alpha=\beta^{-1}\).
Scalar minimality in prime rank makes \(\beta\) minimal over \(F\):
a proper approximation field could only be \(F\), and a scalar
leading term could be removed by a scalar twist. Thus the
valuations of \(1,\alpha,\alpha^2\) are distinct modulo three
if \(e=3\). If \(e=1\), write \(\alpha=\varpi^r u\) with
\(u\in\OO_E^\times\); scalar minimality implies that \(\bar u\) has
degree three over \(k\), so the residues of
\(1,\varpi^{-r}\alpha,\varpi^{-2r}\alpha^2\), namely
\(1,\bar u,\bar u^2\), are \(k\)-linearly independent. In the valuation basis \((\alpha^2,\alpha,1)\) the
matrix of \(\alpha\) and the weights are
\[
 C=\begin{pmatrix}a&1&0\\ b&0&1\\c&0&0\end{pmatrix},
 \qquad c=N_{E/F}(\alpha),\qquad (w_1,w_2,w_3)=(2r,r,0).
\]
Writing \(P\) for the chain radical, the condition for \(Y\in P^i\)
is \(e v_F(Y_{{i'}l})+w_{i'}-w_l\ge i\) for every entry. Put
\(j_+=\lfloor r/2\rfloor+1\) and \(j_-=\lceil r/2\rceil\).

The Whittaker function \(W\) of
\cite[Theorem~D]{PaSt08} is supported in
\(N_3 E^\times (1+P^{j_-})\), by the defining formula for the
extended type group of a maximal minimal stratum.
On the mirabolic it is supported in
\(N_3 H^1\), where \(H^1=U_E^1(1+P^{j_+})\), with value
\(\psi(n)\theta(\varkappa)\) at \(n\varkappa\), with \(\varkappa\in H^1\). Here
\(\theta(1+Y)=\psi(\tr(C^{-1}Y))\) on \(1+P^{j_+}\).
The basis gives the standard upper generic character since
\(\beta e_1=e_2\) and \(\beta e_2=e_3\).

We check occurrence for this particular flag. If
\(M_y\varkappa\in N_3\) with \(\varkappa\in1+P^i\), evaluation
on \(e_1\) gives \(v_E(y^{-1}-1)\ge i\), since \(e_1\) is a
valuation basis vector. Thus the intersection of the extended
group with \(N_3\) lies in \(J^1=U_E^1(1+P^{j_-})\), and on
\(N_3\cap H^1\) the ordinary trace gives exactly the generic
character. These characters agree on the intersection and hence
give a character on \((N_3\cap J^1)H^1\), since \(J^1\) fixes
\(\theta\). It occurs in the type. Indeed the trace on
\(J^1\setminus H^1\) is zero by conjugating with a nontrivially
paired element of the Heisenberg quotient. Character projection
therefore has positive trace, also when the quotient is zero.
This proves the required occurrence without changing the flag.

Put \(L=\lceil h/2\rceil\) and \(D=\lceil h\rceil\), and let
\(S\) be the group of lower triangular matrices with diagonals in
\(1+\varpi^L\OO_F\) and lower-left entry in \(\varpi^D\OO_F\).
We claim the original and transformed adjacent-rank integrals are
supported on \(N_2 S\) and \(N_2 cS\), respectively, in the charts
where the same opposite test function is evaluated at \(g\).

For the original integral write a point in the support as
\(\diag(g,1)=n M_y {\varkappa}\), with \(y\in E^\times\)
and \({\varkappa}\in1+P^{j_+}\). The coefficient functional \(\ell=[1]\)
in our basis gives \(\ell(M_y-I)=\ell({\varkappa}^{-1}-I)\). If
\(v_E(y-1)<j_+\), evaluation on \((y-1)^{-1}\) gives one on
the left and an element of \(\varpi \OO_F\) on the right, as
\(\ell(\pp_E)\subseteq \varpi \OO_F\).
Thus \(M_y {\varkappa}\in1+P^{j_+}\). Left upper elimination on its
upper-left two by two block gives a lower triangular representative
with diagonal entries in \(1+\varpi^{\lceil j_+/e\rceil}\OO_F\)
and lower-left entry in \(\varpi^{\lceil(r+j_+)/e\rceil}\OO_F\).
Indeed the product of the two opposing off-diagonal entries has
field valuation at least \(2j_+/e\), so the pivot correction
preserves both diagonal congruences. These representatives belong
to \(S\). On all the resulting lower representatives in the support
the source value is one: the upper-left block of \(C^{-1}\) is
\(\left(\begin{smallmatrix}0&0\\1&0\end{smallmatrix}\right)\).
Consequently the original integral is nonzero whenever the
opposite test function is one on \(S\).

In the transformed integral the source chart is
\(B(g)=\left(\begin{smallmatrix}0&1\\g&0\end{smallmatrix}\right)\),
with column widths two and one. The third column of \(C^2\) is
\(e_1\) and its lower-left two by two block is
\[
 H=\begin{pmatrix}ab+c&b\\ ac&c\end{pmatrix}
  =c\begin{pmatrix}1&b/c\\0&1\end{pmatrix}
     \begin{pmatrix}1&0\\a&1\end{pmatrix}.
\]
Thus \(B(g)C^{-2}\) equals \(\diag(1,gH^{-1})\)
up to left upper unipotents. Right multiplication by \(C^{-2}\)
preserves the supporting group. Write
\(\diag(1,gH^{-1})=n M_y {\varkappa}\) with
\({\varkappa}\in1+P^{j_-}\). The first vector is fixed by the left side and by
\(n\), so \({\varkappa} e_1=y^{-1} e_1\) gives \(v_E(y-1)\ge j_-\).
Eliminating the upper entry of the lower-right block therefore
gives
\[
 gH^{-1}\in N_2
 \begin{pmatrix}d_1&0\\p&d_2\end{pmatrix},\qquad
 d_i\in1+\varpi^L\OO_F,\qquad
 v_F(p)\ge\lceil(r+j_-)/e\rceil.
\]
Here \(L=\lceil j_-/e\rceil\). The elementary symmetric functions of the roots (with multiplicities) of the characteristic polynomial of \(\alpha\) give
\(v_F(a)\ge D\) and \(v_F(b/c)\ge-\lfloor r/e\rfloor\).
In particular \(v_F(pb/c)\ge L\). The bottom row of
\(c^{-1}\left(\begin{smallmatrix}d_1&0\\p&d_2\end{smallmatrix}\right)H\)
is \((p+(d_2+pb/c)a,d_2+pb/c)\), and its determinant is \(d_1d_2\).
Eliminating its upper-right entry proves \(g\in N_2 cS\). This
support computation uses no scalar action of a field element on
the extended type.

Compare \(\tau\) with \(\tau'=1\boxplus\omega_\tau\).
Put \(f=2+2t\), \(f_0=\max(1,a(\omega_\tau))\le\lfloor t\rfloor+1\).
We give opposite Whittaker vectors \(W_0\) for
\(x\mapsto\psi(-\varpi x)\), of conductor ideal \(\OO_F\),
with value one at the identity and right character
\(k\mapsto\omega_\tau(k_{22})\) on \(K_0(\varpi^f)\)
and \(K_0(\varpi^{f_0})\), respectively.

For \(\tau\) take the Kirillov function
\({\bf1}_{\OO_F^\times}\). It is fixed by the integral
upper unipotents and \(\diag(\OO_F^\times,1)\).
Its right translate by the reversing matrix is supported
on order \(-f\) in the Kirillov model. Indeed in the
rank-two standard functional equation every ramified Mellin
coefficient on the direct side vanishes, and an unramified
twist gives a single dual monomial of exponent \(f\)
since both Euler factors are one. Mellin inversion gives
the asserted support, unchanged by the central character
relating inverse transpose and right reversal. Thus lower
unipotents of grade \(f\) fix the vector. These subgroups
and the centre give the claimed law by triangular
elimination. For \(\tau'\) use the section supported on the
opposite Borel times \(K_0(\varpi^{f_0})\), with diagonal
characters \(1,\omega_\tau\) and the indicated right
character. The two laws agree on the intersection.
The upper Jacquet integral at one is the volume of
\(\OO_F\), since \(k_{11}\) is a unit on this subgroup.
Normalize to value one. Set
\[
 d=\diag(\varpi^{-1},1),\qquad W_i(g)=W_0(dgd^{-1}).
\]
These opposite test functions have character \(\psi^{-1}\). For
\(g\in S\) the lower-left entry of \(dgd^{-1}\) lies in
\(\varpi^{D+1}\OO_F\) and its bottom-right entry belongs to
\(1+\varpi^L\OO_F\). Since \(2t\) is an integer and \(h>2t\),
\[
 D+1\ge f\ge f_0,\qquad L\ge\lfloor t\rfloor+1.
\]
Both test functions equal one on \(S\), and coincide on every
central translate of \(N_2 S\)
by their identical central characters. The original and dual
integrals for the two tests are therefore separately equal, with the
same quotient measures, absolute-value weights and signs. The
functional equation, trivial Euler factors and multiplicativity
give the stated analytic product.

For the Weil parameters \(V\) of \(\tau\) and \(A\) of \(\pi\),
the virtual representation \(V-1-\det V\) has dimension zero,
trivial determinant and all breaks at most \(t<h/2\).
Deligne--Henniart \cite[Theorem~4.6]{DeligneHenniart} gives
the identical arithmetic product. The two standard factors match
by the rank-three scalar comparison. Unramified transport and
change of additive character preserve the comparison.
\end{proof}

\begin{proposition}[A lower ramified quadratic test against a totally ramified cubic]
\label{prop:lower-ramified-quadratic-cubic}
Let \(\pi\) be a supercuspidal attached to a character \(\xi\) of a
totally tamely ramified cubic field \(E/F\), of positive Swan conductor
\(s\) prime to three. Let \(\tau\) be a scalar-minimal ramified
quadratic supercuspidal of odd Swan conductor \(r\) with
\(r/2<s/3\). The factors of the pair and of the corresponding
Weil tensor agree. With ordinary coefficients \(\beta_3,\beta_2\),
type labels \(\zeta_3,\zeta_2\), and characteristic
polynomials \(f_i(Z)=N_{E_i/F}(Z+\beta_i)\), their common
central phase for the logarithmic character is
\[
  \eps_F(\pi)^2\,
 \zeta_3(f_2(\beta_3)/\beta_3^2)^{-1}
 \zeta_2(f_3(\beta_2))^{-1}\psi_F(\Tr_{E_2/F}\beta_2).
\]
Here \(E_3=E\), the cubic field argument is principal, and \(\eps_F(\pi)\)
is the central standard factor. This includes \(r=1\). The common tensor Swan is \(2s\).
\end{proposition}
\begin{proof}
Put \(a=\lceil s/3\rceil\), \(d=3a-s\), \(t=(r+1)/2\),
\(j=\lceil s/2\rceil\), \(Y=T^a\beta_3\), \(X=T^a\beta_2\).
Then \(d\in\{1,2\}\), \(a\ge t\) and
\(v_F(X)>d/3\), using the valuation extended to an algebraic
closure. The minimal cubic stratum has field \(E\) and inducing group
\(J=E^\times(1+\frP^j)\) for the chain
\(\{\pp_E^i\}\). Its inducing representation \(\Lambda\)
is ordinary of coefficient \(\beta_3\) on
\(1+\frP^{\lfloor s/2\rfloor+1}\).
On \(U_E^1\) it is scalar by the defining simple character.
That scalar \(\zeta_3\) agrees with \(\xi\) on principal
units since the lower-rank rectifier is tame.

Write \(g(Z)=Z^2+pZ+n\) for the polynomial of \(X\).
Divide the monic cubic polynomial \(f\) of \(Y\) by \(g\):
\[
 f(Z)=(Z+l)g(Z)+m_0+m_1Z,\qquad
 R=g(Y),\quad B=f(X)=m_0+m_1X .
\]
In the cubic basis \((1,Y,R)\) the weights are \(0,d,2d\),
distinct modulo three since the leading term of \(R\) is \(Y^2\).
The generic character for \(\psi_a=\psi_F(T^{-a}\cdot)\) has
unit coefficients on both simple roots, and the upper-left block
of \(M_Y\) is the companion \(G=M_X\). In the adjacent-rank
dual integral define
\[
 P(g_0)=\begin{pmatrix}0&0&1\\
                (g_0)_{11}&(g_0)_{12}&0\\
                (g_0)_{21}&(g_0)_{22}&0\end{pmatrix}.
\]
Since \(YR=lR+m_0+m_1Y\), multiplication gives
\[
 U=P(M_B^{-1})M_R=
 \begin{pmatrix}1&l&l^2+m_1+pl+n\\
                 0&1&l+p\\0&0&1\end{pmatrix},\qquad
              \psi_a(U)=\psi_a(p).
\]
The coefficients \(l,l+p\) have valuations at least
\(\lceil d/3\rceil\), and the last entry of the first row has
valuation at least \(\lceil2d/3\rceil\); these follow from the
coefficient bounds of \(f\) and \(v_F(X)>d/3\).
Thus \(U\) preserves the chain. Since \(M_R\) commutes with
\(M_Y\), the lower-right block of \(UM_YU^{-1}\) is
\(M_B^{-1}G M_B=G\).

Compare with the quadratic principal series \(1\boxplus1\)
using the monomial cubic basis \((1,Y,Y^2)\) and the nilpotent
quadratic companion \(G_*=J_2\), where \(J_2e_1=e_2\).
In these unscaled coordinates the reference has \(R_*=Y^2\),
\(B_*=f(J_2)\), and the same polynomial upper formula with
\(p=n=0\). The change-of-basis matrix \(P\) with last column
\((n,p,1)^t\) and the other columns standard belongs to
\(N_3\cap(1+\frP)\), since \(v_F(X)>d/3\).
Both upper matrices \(U\) and \(U_*\) belong to the same
group: \(d\) and \(2d\) are nonzero modulo three.
For \({\varkappa}=1+Z\in1+\frP^j\) and any such matrix \(V\),
the commutator \((V{\varkappa}V^{-1}){\varkappa}^{-1}\) belongs to
\(1+\frP^{j+1}\), and its inducing value is
\[
 \psi_a\bigl(\Tr(M_Y(VZV^{-1}-Z))\bigr).
\]
The omitted product terms have chain depth \(2j+1>s\).
Consequently the value on a conjugated block divided by its
ordinary trace character is independent of these changes of basis.
This assertion compares the whole matrix coefficient on its
possible middle digit.

We use the cubic Whittaker vector \(W_v(n x)=\psi_a(n)L(\Lambda(x)v)\)
on \(N_3J\), extended by zero, with an equivariant functional
\(L\) on \(N_3\cap J\). In the real coordinates use the same
function conjugated by \(P\). The row-ideal and first-column
arguments of Proposition~\ref{rev-period-prop-4} apply to the
period-three chain. In particular, a member \(M_e k\) of \(J\)
fixing a nonzero covector has \(e\in U_E^j\) since the image
ideals of that covector on the chain repeat up to multiplication
by \(T\) every three steps. A member fixing \(1\in E\) has
the same property by applying \(k\) to \(1\). In either case
the field part is absorbed into \(1+\frP^j\).

Write \(H\) for the two-by-two block of \(1+\frP^j\)
in the top or bottom two coordinates. Their weight differences
are the same. The diagonal, upper and lower depths are
\(\ell=\lceil j/3\rceil, b=\lceil(j+d)/3\rceil,
 e=\lceil(j-d)/3\rceil\). For both parities \(b+\ell=a+1\),
\(\ell\ge\lceil t/2\rceil\), and
\(e+a-t\ge\lfloor t/2\rfloor\); for \(d=2\) use \(t\le a-1\).
The two original integrals are supported on \(N_2H\).
Transport the quadratic vector by
\(\diag(1,T^{a-t})\), and the level-one spherical
reference by \(\diag(1,T^a)\).
Removing the upper entry by a left row operation makes its
denominator error invisible since \(b+\ell=a+1\).
The remaining lower triangular entries lie in the ordinary
subgroup by the two preceding inequalities. The test contributes
exactly the inverse of the top-block trace character in either
case. The commutator calculation for \(P\) therefore identifies
the original integrands, including their common middle values.

One can choose \(L,v\) so this integral is nonzero.
For odd \(s\) the character type already has the ordinary law
on the whole block. For even \(s=2j\) we have \(j\equiv d\pmod3\).
The only upper root of exact chain grade \(j\) is \((1,3)\),
and the only such digit in the top block is \((2,1)\).
Their parameter depths are \((j+2d)/3\) and \((j-d)/3\).
The commutator pairing for their residue parameters \(y,z\) is
\(\Psi(yz)\): its root is \((2,3)\), the depths sum to \(a\),
and \((M_Y)_{32}=1\). Ordinary laws hold at all higher grades.
The nondegenerate pairing translates the eigenspaces on either
root through all its residue characters. Choose a nonzero
functional \(L\) trivial on the exact upper digit, which gives
the required character on \(N_3\cap J\). Its restriction to the
invariant space of the lower digit is nonzero: otherwise
translation by the upper root would make it zero on every
lower eigenspace. Take \(v\) in that invariant space with
\(L(v)\ne0\). In the reference monomial basis the trace is zero
on that lower digit, so the normalized original integral is its
positive quotient volume times \(L(v)\).

In the dual integral change the quadratic variable by inverse
transpose and the long Weyl element, obtaining the cubic
argument \(P(g_0)\). Now
\(P(g_0)M_R=\diag(1,g_0M_B)U\) fixes the first
basis vector. The condition that $P(g_0)M_R$ fix the first basis vector forces the support to be exactly the block domain \(g_0\in N_2HM_B^{-1}\), with
possible zero matrix coefficients retained there. The reference
uses \(B_*\) instead. Remove the left upper matrix, then apply
the previous commutator calculation to the lower block.
Its trace is given by the lower-right block of \(UM_YU^{-1}\),
and cancels with the same quadratic character.
The remaining cubic matrix coefficient in both integrals has
the same right action of \(M_{Y^2}^{-1}\): the ratio
\(R/Y^2\) is a principal field unit and therefore acts by
\(\zeta_3(R/Y^2)\). The reference quadratic rightmost
field matrix is scalar times a level-one element after its
weighting: \(B_*=f(0)I+f'(0)J_2\), where \(v_F(f(0))=d\)
and \(v_F(f'(0))\ge\lceil 2d/3\rceil\).
Thus the quadratic right action relative to the reference
is \(\zeta_2(B)^{-1}\). The upper generic values have ratio
\(\psi_a(p)\). Both determinant valuations are \(2d\), and
right translation preserves the quotient measures. Finally
\(R/Y^2=f_2(\beta_3)/\beta_3^2\) and \(B=T^{3a}f_3(\beta_2)\).
Restoring the additive character cancels the test central
character on \(T^{3a}\). The reference factor is
\(\eps_F(\pi)^2\) by multiplicativity. This gives the
claimed expression, with logarithmic exponent \(2s\).

For every odd \(r\), including \(r=1\), apply
Proposition~\ref{prop:tamelabel} to the tame cubic \(E/F\).
The quadratic restriction has coefficient \(\beta_2\), field
\(D=EE_2\) and label
\[
 z\longmapsto \Delta_{E/F}(T)^{v_D z}
                \zeta_2(N_{D/E_2}z).
\]
Indeed \(D/E_2\) is separable of degree three even if \(E_2/F\)
is inseparable. The norms in the other direction are the
determinants of multiplication. The differentials \(dT/T\) and
\(dz_E/z_E\) agree in a tame coordinate \(T=u z_E^3\),
\(u\in k^\times\). Since \(s>3r/2\), the high scalar
rank-two standard formula over \(E\) applies to \(\xi\)
with coefficient \(\beta_3\). The unramified sign is raised
to \(v_D(\beta_2+\beta_3)=-2s\). Induction and the projection
formula thus give the central phase
\[
 \eps_F(\pi)^2\zeta_2(f_3(\beta_2))^{-1}
 \psi_E(\Tr_{D/E}\beta_2)\,
 \xi\bigl(N_{D/E}(1+\beta_2/\beta_3)\bigr)^{-1}.
\]
Indeed the squared induction constant times \(\eps_E(\xi)^2\)
is \(\eps_F(\pi)^2\) by the rank-three standard comparison.
The last norm is principal, and trace transitivity repeats
\(\Tr_{E_2/F}\beta_2\) three times. This gives
the asserted phase.

Unequal ranks give both Euler factors
one, and determinant covariance and the dual functional equations
restore the other normalizations.
\end{proof}

\begin{corollary}[All quadratic tests below the totally ramified cubic break]
\label{cor:lower-quadratic-cubic-all}
With the same cubic source, the comparison holds for every
quadratic supercuspidal of break strictly less than \(s/3\).
\end{corollary}
\begin{proof}
Transfer any scalar factor of the quadratic test to the cubic
source if its break is less than \(s/3\). Such a transfer preserves
the cubic minimal Swan \(s\), the totally ramified field, and the
label twisted by the norm: a character of integral break
below \(s/3\) contributes only lower ordinary digits.
For a scalar-minimal ramified remainder apply
Proposition~\ref{prop:lower-ramified-quadratic-cubic}.
For a type induced from an unramified quadratic \(K/F\), remove
successive rational leading digits by scalar norm characters.
What remains has regular leading residue or depth zero. The
depth-zero test follows from strict separation, as in
Proposition~\ref{prop:local-positive-cubic-tame-quadratic}.

Suppose the remaining unramified test is positive of break
\(m<s/3\), inducing character \(\eta\), and ordinary coefficient
\(\beta_2\) of valuation \(-m\). We use the same polynomial
calculation with \(X=T^a\beta_2\). In its type basis
\((1,T^m\beta_2)\) transport the quadratic vector by
\(\diag(1,T^{a-m})\). Since \(m\le a-1\),
the diagonal depth \(\ell\) and the weighted lower depth
\(e+a-m\) in that proof are at least \(\lfloor m/2\rfloor+1\).
Thus the entire lower triangular factor is ordinary even when
the unramified quadratic representation has a middle digit.
The field action is needed only on \(B=f(X)\). Here
\(v_F(f(0))=d\) and \(B/f(0)\in U_K^1\), since
\(v_F(X)>d/3\) and every nonconstant term has greater valuation
than \(f(0)\). Therefore it acts by the unramified field
label \(\zeta_2=\unr_K(-1)\eta\): the scalar
acts by the central character, the principal field unit by the
simple character. The proof of the proposition now gives exactly
the same analytic phase and exponent.

Arithmetically put \(D=EK\), unramified quadratic over \(E\).
The restriction of the quadratic parameter is
\(\Ind_{D/E}(\eta\circ N_{D/K})\); its top
residue is still regular, since the tame ramification index three
is prime to the residue characteristic. Its ordinary coefficient for the trace-pulled differential is \(\beta_2\). On the last digit this follows from \(N_{D/K}(1+x)\equiv1+\Tr_{D/K}(x)\) modulo terms of twice the depth. The label is
\(\unr_{D}(-1)(\eta\circ N_{D/K})
=\zeta_2\circ N_{D/K}\), because \(D/K\) has residue degree one.
For this unramified type the high scalar identity follows directly
from Tate's integral. Put \(\eta_D=\eta\circ N_{D/K}\),
\(\xi_D=\xi\circ N_{D/E}\), and \(C=\beta_3+\beta_2\).
On the midpoint \(v_Dx\ge\lceil s/2\rceil\), the character
\(\eta_D\) is ordinary. The change of its normalized integrand is
\(\psi_D(\beta_2x^2/(1+x))\), which is trivial since
\(2\lceil s/2\rceil-3m>0\). Hence, with the complete character values,
\[
 \frac{\eps_D(\eta_D\xi_D)}{\eps_D(\xi_D)}
 =\eta_D(C)^{-1}\xi_D(C/\beta_3)^{-1}\psi_D(\beta_2).
\]
The induced scalar factor is
\(\eps_E(\xi)\eps_E(\xi\omega_{D/E})
 =(-1)^s\eps_E(\xi)^2\). Its sign equals
\(\unr_D(-1)(C)^{-1}\), since \(v_D(C)=-s\).
Norm and trace transitivity therefore give the same cubic standard
square, field values and trace character as in the proposition.
\end{proof}

\subsubsection{Unramified cubic types and common integral breaks}

\begin{proposition}[Unramified cubic and quadratic types at unequal or common odd breaks]
\label{prop:unramified-cubic-quadratic-unequal}
Suppose the cubic and quadratic types come from unramified fields $L/F$ and $K/F$, respectively. For a scalar-minimal positive-depth cubic type the automorphic and arithmetic factors agree at unequal breaks, and at a common odd positive break.
\end{proposition}
\begin{proof}
Write $h_3,h_2$ for the breaks, $\theta,\eta$ for the Weil labels and $\beta,H$ for their ordinary coefficients in $L,K$. The original field labels are $\Lambda_3=\theta$ and $\Lambda_2=\unr_K(-1)\eta$. At a lower break remove scalar leading digits and transfer them to the higher factor. On the higher cubic factor this preserves its regular leading residue. On the higher quadratic factor the scalar-leading test formula of Proposition~\ref{rev-period-prop-5} applies. At equal break, a scalar leading quadratic digit may first be removed and transferred to the cubic factor, whose residue remains cubic; the resulting quadratic break is lower. Thus at equal break it suffices to treat regular leading residues in both fields. The two residue orbits are then disjoint since $k_3\cap k_2=k$. If one break is zero, use the tame comparisons already proved. Hence in the remaining cases the common scaling index \(h=\max(h_2,h_3)\) is positive.

Put $h=\max(h_2,h_3)>0$, $A=T^h\beta$, $Z=T^h H$, $g_Z(Y)=Y^2+pY+n$, $f_A(Y)=Y^3+dY^2+eY+f$. Let $l=\lceil h/2\rceil$, $b=\lfloor h/2\rfloor+1$. In the cubic power basis use the upper unipotent change of basis $P$ to $(1,A,g_Z(A))$. Put $B=P^{-1}M_A P$, $G=M_Z$ in $(1,Z)$, $R=g_Z(B)$, $Q=f_A(G)$, and
\[
 P_0(g)=w_3\diag(w_2g,1)
 =\begin{pmatrix}0&0&1\\g_{11}&g_{12}&0\\g_{21}&g_{22}&0\end{pmatrix},
 \qquad U=P_0(Q^{-1})R .
\]
All endpoint matrices are integral units: reduction of the two polynomials has no common root, including for the nilpotent lower reference used below. The top-left block of $B$ is $G$; the upper two entries of its third column are the coordinates of $f_A(Z)$ and its bottom entry is $c=d+p$. Indeed these statements follow by division of $Yg_Z(Y)$ by the cubic polynomial. Now $R e_1=e_3$; the upper two entries of $R e_2$ are those of $f_A(Z)$, and those of $R e_3=(B+p)R e_2+n R e_1$ are those of $(Z+c+p)f_A(Z)$. Hence $U$ is upper unipotent with consecutive upper entries $c$ and $d$. Its generic value for $\psi_h$ is $\psi_h(p)$. As $R$ commutes with $B$, the lower-right block of $U B U^{-1}$ equals $Q^{-1}GQ=G$.

The adjacent-rank functional equation has original integrand
$W_3(\diag(g,1))W_2(g)$ and dual integrand
$W_3(P_0(g))W_2(g)$ on $N_2\backslash\GL_2$, in contragredient coordinates as in
Proposition~\ref{rev-unr-jpss-transport}; at the centre the determinant weights are one. We use the upper
and ordinary probability projectors on $(N_j\cap \mathsf K_l^{(j)})\mathsf K_b^{(j)}$ for the opposite
generic seeds as in Proposition~\ref{rev-period-prop-5}, with $\psi_h$.

For a lower, primitive unramified type of depth $h_0<h$ in rank $j$, the weight from its automorphic integral
power basis to the powers of $T^h\beta_0$ is $\diag(1,T^{h-h_0},\ldots,T^{(j-1)(h-h_0)})$.
A lower triangular $\mathsf K_l$ factor therefore has diagonal depth $l$ and off-diagonal lower depth at
least $l+h-h_0$, all at least $\lfloor h_0/2\rfloor+1$. Its Whittaker value is the ordinary value,
even for even $h_0$. The lower raw value at ${\varkappa}\in \mathsf K_l$ consequently has exactly the expansion
\eqref{rev-period-eq-5-3}, with the grouped coefficient matrix occurring in \eqref{rev-period-eq-5-3}: its linearizing remainder depends only
on the residue of that matrix and on the first digit of ${\varkappa}$. Because the linearizing remainder depends only on the residue of the coefficient matrix and the first digit of ${\varkappa}$, the lower principal-series reference with nilpotent Jordan matrix has the identical expansion, using the weighted $\mathsf K_1$-fixed generic seed.

For a positive-depth high unramified cubic type take its ordinary generic vector from the maximal simple
type; on $\mathsf K_b$ it has the ordinary law and the upper projection preserves value one (upper
generic law on the upper factor). The high quadratic vectors, including scalar-leading ones, are those of Proposition~\ref{rev-period-prop-5}.

Here the support argument requires no free column. In the original integral the right upper cross column of depth $l$ in the cubic projector gives $e_2g\equiv e_2\bmod T^b$ by comparison with its left generic character. Lemma~\ref{rev-unr-determinant} and the identical upper-middle commutator used in \eqref{rev-unr-original} give $g\in N_2\mathsf K_b$. Indeed the last middle row vanishes and the $E_{12}$ commutator forces the first diagonal digit to vanish. Both ordinary traces cancel, by the top-left block of $B$, leaving the positive quotient volume. In the dual integral the right lower cross row $y$ of depth $b$ is conjugated by $P_0(g)$ to the left upper row $yg^{-1}$. Its ordinary trace is $y Qe_1$, so $g^{-1}e_1\equiv Qe_1\bmod T^l$. The same determinant lemma gives $g={\varkappa}Q^{-1}$ with ${\varkappa}\in \mathsf K_l$ on the left quotient. On this whole candidate domain retain the two Whittaker values. The translated measures and determinant weights coincide with the reference.

When $h_2>h_3$, replace the cubic source by the spherical principal series of three trivial characters, with $A_*=J_3$. The two cubic matrices agree modulo $T$. The matrices $R_i,U_i$ in their respective grouped bases consequently agree modulo $T$, $i=A,*$. To compare the cubic values, move the source projector variable $t$ through $R_i^{-1}$ in
$P_0({\varkappa}Q_i^{-1})=\diag(1,{\varkappa}) U_i R_i^{-1}$. The rightmost field factor acts on the raw lower source by $\Lambda_3(g_Z(A))^{-1}$; it is a scalar times a principal field unit. On the reference it acts by one because the weighted nilpotent polynomial has scalar reduction and remaining terms in $\mathsf K_1$. In \eqref{rev-period-eq-5-3} the linear $t$ term cancels the projector by centralization of $R_i$, and the ${\varkappa}$ term is $\tr(G({\varkappa}-I))$ by the displayed block identity for $U B U^{-1}$. The product trace and middle correction are identical in the two calculations, since their inputs agree modulo $\mathsf K_{l+1}$ and $2l+1>h$. On the high test only $Q_AQ_*^{-1}=f_A(Z)/Z^3$ is needed. It belongs to $1+T\OO_F[Z]$, with principal field eigenvalue even for scalar-leading tests. Leave the common translation by $Q_*^{-1}$ in both integrands. The generic factors $\psi_h(p)$ from $U_i$ coincide. Removing powers of $T$ by additive covariance yields the automorphic factor
\[
 \eps_F(\tau)^3\,\Lambda_3(g_H(\beta))^{-1}
        \Lambda_2(f_\beta(H)/H^3)^{-1},
 \qquad g_H(Y)=N_{K/F}(Y+H),\quad f_\beta(Y)=N_{L/F}(Y+\beta).
\]

When $h_3>h_2$, compare the quadratic test instead with the reference $Z_*=J_2$. The two grouped bases $P_i$ and the two $U_i$ are congruent modulo $T$. The same fixed high cubic vector in the original monomial basis may be used: conjugation by an integral upper unipotent preserves the projector subgroup and transports its character exactly. In the dual integral the two high field elements have ratio $g_Z(A)/A^2\in U_L^1$. This has the principal field action on the projected high vector, since it centralizes $M_A$ and is the identity modulo $T$. Leave the common translation by $A^{-2}$ unevaluated. It preserves the $\mathsf K_b$ ordinary law.

After extracting the left upper element, the two arguments of this vector are
\[
  {\varkappa}_i=P_i U_i^{-1}\diag(1,{\varkappa})U_i P_i^{-1}.
\]
They agree modulo $\mathsf K_{l+1}$. Consequently their values after removal of $\psi_h(\tr(M_A({\varkappa}_i-I)))$ are identical: their difference is determined by the $\mathsf K_b$ law, with multiplication error at least $b+l>h$. The traces are exactly $\tr(G_i({\varkappa}-I))$ by the block identity. These cancel the two lower test traces. In its projector move $t$ through $Q_i^{-1}$ before applying \eqref{rev-period-eq-5-3}; $Q_i\bmod T$ and $G_i\bmod T$ agree with their reference values, so the product trace and finite middle remainder agree by the $\mathsf K_{l+1}$-invariance and block-trace identity just established. The low field action is $\Lambda_2(f_A(Z))^{-1}$ since $f_A(Z)$ is a scalar times a principal field unit; the reference polynomial in the weighted $J_2$ acts trivially. The ratio of the generic values of $U_i$ is $\psi_h(p)=\psi_F(\Tr_{K/F}H)$. Thus the automorphic factor is
\[
 \eps_F(\pi)^2\,\psi_F(\Tr_{K/F}H)
       \Lambda_3(g_H(\beta)/\beta^2)^{-1}\Lambda_2(f_\beta(H))^{-1}.
\]

At an equal odd break take the first comparison: now $l=b$, there is no middle term, and both regular leading types are one-dimensional on their full inducing groups. All endpoint matrices normalize $\mathsf K_b$ and preserve the relevant ordinary trace by centralization. We use their field labels even when their residues are nonscalar. The original and dual ordinary traces cancel because the lower-right block of $U B U^{-1}$ is $Q^{-1}GQ=G$. This gives the first displayed formula with the two labels.

For the arithmetic evaluation use the cubic or quadratic extension of constants belonging to the lower
field. Since $[L:F]=3$ and $[K:F]=2$ are coprime, $LK$ is a field, its two character pullbacks give the
tensor character, and the larger-degree source's Galois orbit is still regular over the smaller field.

For $h_3>h_2$, over $L$ the lower quadratic Galois representation is induced from $LK/L$ with character
$\eta\circ N_{LK/K}$. Its upper scalar twist by $\theta$ is evaluated by the rank-two standard
upper-character formula, with the trace $\psi_F(\Tr_{K/F}H)$ since $[L:F]$ is odd.
The unramified quadratic rectifier on $LK/L$ is exactly the norm pullback of $\unr_K(-1)$.
This gives the second formula.

For $h_2>h_3$, over $K$ the cubic character $\theta\circ N_{LK/L}$ is twisted by the upper scalar
$\eta$. Equivalently evaluate its single Tate character over $LK$ in the centred rank-one unit
integral. Compared with the scalar reference, translating the centre from $H$ to $H+\beta$ gives the two
norm arguments in the first formula; the additive ratio $\psi_{LK}(\beta)$ is one since
$[LK:L]=2$. The middle contribution, when $h_2$ is even, agrees with that of the reference because
$H+\beta$ and $H$ have identical leading residue and the lower character is ordinary on midpoint units
($2l=h_2>h_3$).

For equal odd depths the two residues never cancel and the ordinary centred evaluation has no middle
factor. The cubic unramified induction constant cancels against the corresponding reference (the
unramified cubic eigencharacters multiply to one), and the quadratic induction constant and uniformizer
action are the ones already present in $\eps_F(\tau)^3$. Equivalently apply unramified induction to the
reference on both sides before taking the quotient. The dual and spectral assertions follow from
covariance and the conductor comparison.
\end{proof}

\begin{corollary}[All quadratic tests below an unramified cubic break]
\label{cor:lower-quadratic-unramified-cubic}
Let the cubic source have an unramified cubic inducing field \(L\)
and regular leading residue at positive depth \(h\). Its factors agree with the arithmetic tensor factors for every
quadratic supercuspidal of smaller break.
\end{corollary}
\begin{proof}
For an unramified inducing quadratic field use
Proposition~\ref{prop:unramified-cubic-quadratic-unequal}.
Transfer a scalar of smaller break from a ramified type to the
cubic source by its norm. The regular cubic leading residue
is preserved. It remains to take a minimal ramified test of
Swan \(2t-1\) with \(t\le h\), ordinary coefficient
\(\beta_2\), type field \(E_2\), and field label \(\zeta_2\).

We use the higher cubic calculation in the proof of
Proposition~\ref{prop:unramified-cubic-quadratic-unequal}.
Write \(A=T^h\beta_3\), \(Z=T^h\beta_2\), and compare with
\(Z_*=J_2\). The polynomial of \(Z\) reduces to \(Y^2\),
even when \(t=h\), while \(A\) has irreducible cubic residue.
Thus the endpoint matrices are units; the two cubic grouped
bases and their upper matrices agree modulo \(T\).
The upper and ordinary projectors give the same original
domain \(N_2\mathsf K_b\) and the same two translated dual domains
from \(N_2\mathsf K_l\), with \(l=\lceil h/2\rceil\) and
\(b=\lfloor h/2\rfloor+1\).

For the lower raw quadratic vector conjugate its integral
basis by \(\diag(1,T^{h-t})\). After a left
upper row operation on \(\mathsf K_l\), the diagonal entries start
at depth \(l\ge\lceil t/2\rceil\), and the lower entry
at \(l+h-t\ge\lfloor t/2\rfloor\). These are precisely the
ordinary thresholds in the period-two order. The upper
denominator correction at even \(h\) is the same function of
the first digit as for the nilpotent reference, since the
reduced companion is exactly \(J_2\). This is the rank-two
expansion \eqref{rev-period-eq-5-3} used in the cited proof.
The field action at \(f_A(Z)\) is the \(\zeta_2\)-value
on the raw vector. On the cubic side
\(g_Z(A)/A^2\in 1+T\OO_L\), since both nonleading
coefficients of \(g_Z\) are divisible by \(T\). It acts by
the principal field character. The remaining upper
generic ratio is \(\psi_F(\Tr_{E_2/F}\beta_2)\).
This proves the same automorphic comparison with \(\eps_F(\pi)^2\)
as in the higher cubic calculation, including every middle value.

Over \(L\), Theorem~\ref{thm:quadratic-unramified-unit-lift}
and its Swan-one calculation identify the restriction of the
quadratic parameter with the quadratic type having coefficient
\(\beta_2\) and field character \(\zeta_2\circ N_{E_2L/E_2}\);
the constant-extension sign at degree three is one.
We apply the high scalar standard formula over \(L\) to the
cubic inducing character. The squared scalar Tate factor and
squared induction constant combine to \(\eps_F(\pi)^2\);
the two field norms are the ones above and the trace of
\(\Tr_{E_2/F}\beta_2\) is repeated three times.
This proves the claimed arithmetic identity.
\end{proof}

\begin{proposition}[Common even break for an unramified cubic and quadratic]
\label{prop:unramified-cubic-quadratic-even}
For regular leading residues in the unramified cubic and quadratic fields and a common positive even break, the arithmetic and Rankin--Selberg pair factors agree.
\end{proposition}
\begin{proof}
Write $h=2l>0$, $b=l+1$, and use $A,Z,B,G,P,R,Q,U,P_0$ from Proposition~\ref{prop:unramified-cubic-quadratic-unequal}. Fix the labels and evaluate the central factor for $\psi_h$. For each $d\ge1$ pass to $F_d=k_d((T))$, $[k_d:k]=d$. For each of the two fields form its tensor product with $F_d$ and norm-pull the Weil character. If the degree $r\in\{2,3\}$ divides $d$, take the principal series of the $r$ constituent characters; otherwise take the rank-$r$ supercuspidal attached by the rank-$r$ correspondence to the regular induced parameter. These representations have the indicated rank-$r$ parameters by the individual correspondence. An unramified twist can first be removed from each original input, so that all central factors have modulus one. The residual companion is regular semisimple in all cases, and the cubic and quadratic characteristic polynomials are relatively prime after every constant extension.

Over every $k_d$, the finite Heisenberg calculation has the following form. For a rank $r$ ordinary coefficient with residual matrix $C$, the normalized middle operators $D_C(Y)$ of \eqref{eq:even-nonmatching-8} satisfy
\[
 D_C(Y)D_C(Y')=\Psi_d(\tr(CYY'))D_C(Y+Y').
\]
Their symplectic quotient is $M_r(k_d)/k_d[C]$. The action on the radical $k_d[C]$ is the field-character value on $1+T^l y$ divided by its ordinary linearization, exactly as in \eqref{eq:even-nonmatching-48}. The strictly upper Lie algebra is a Lagrangian modulo the radical: it is isotropic by the companion shape and its intersection with $k_d[C]$ is zero, since an upper polynomial multiplier killing $e_1$ must be zero. The same assertion applies in the grouped basis because the basis change is upper unipotent. The normalized Whittaker matrix coefficient is that of its unique upper-fixed line. For a nonsplit field the intersection of the extended type
group with the upper unipotent group is contained in the first
type group \(J^1\): a field multiplier times an element of
\(\mathsf K_l\) fixing the first basis vector has multiplier in
\(1+T^l\OO\) by evaluation on that vector. Here \(\OO\) denotes
the integers of the field. On the upper intersection with
\(\mathsf K_b\) the ordinary law is the generic character.
The upper-fixed line for the normalized operators therefore
supplies the required generic occurrence. The ordinary and
mirabolic restrictions of the normalized vector follow from \cite[Corollary~4.8 and Theorems~5.4, 5.6 and~5.8]{PaSt08} and the normalized vector of Lemma~\ref{lem:even-common-jpss}.

For the split case, in the diagonal eigenbasis take the ordinary subspace of
the normalized principal series consisting of sections supported on $B_{\rm up} S \mathsf K_l$ with
right $\mathsf K_b$ ordinary character, where $S$ evaluates the power basis at the distinct integral
roots. Its compatibility on $B_{\rm up}\cap S \mathsf K_b S^{-1}$ is precisely the ordinary character
law of its inducing characters. It is the induced model on the lower-triangular off-diagonal middle
digits, of dimension $|k_d|^{r(r-1)/2}$, with the displayed Heisenberg law and the product of the characters on the radical. Conjugation by diagonal field units, after dividing by their inducing
characters, permutes this lower-unipotent model. In particular this implements the torus action with
determinant one, since the residual torus has odd order.

All lower-left initial minors of the evaluation matrix $S$ are Vandermonde units, also after the grouped
upper basis change. Thus $S\in B_{\rm up}(\OO)w N(\OO)$ in integral Bruhat coordinates. The upper middle
group acts transitively and freely on the support digits since its Lie algebra is complementary to that
of the conjugated Borel. Its generic line therefore has nonzero value at $wn_0$ for $B_{\rm up}S=B_{\rm
up}w n_0$. The Vandermonde-unit Bruhat coordinates imply that the Jacquet support in $N$ is precisely $n_0(N\cap \mathsf K_l)$; the generic character cancels there. This identifies the normalized
upper-fixed coefficient with the principal-series Whittaker coefficient.

The original and dual support cuts of Proposition~\ref{prop:unramified-cubic-quadratic-unequal} use only the right upper and ordinary laws, so apply to the split models as well. Write $q_d=|k_d|$. After division by the original quotient volume, the dual quotient is
\[
 q_d^{-1}\sum_{Y\in M_2(k_d)}
 \mathcal L_3\!\left(D_{\bar B}(\bar U^{-1}\diag(0,Y)\bar U)\,
                T_{\bar B}(\bar R)^{-1}v_3\right)
 \mathcal L_2\!\left(D_{\bar G}(Y)\,T_{\bar G}(\bar Q)^{-1}v_2\right)
\]
times the two inverse unit labels at $R,Q$ and $\psi_h(p)$. Here $T$ denotes the normalized torus action after removal of the complete character, as in \eqref{eq:even-nonmatching-13}--\eqref{eq:even-nonmatching-14}. Indeed put $g={\varkappa} Q^{-1}$, so $P_0(g)=\diag(1,{\varkappa})U R^{-1}$. The left upper translation yields $\psi_h(p)$ and the two ordinary linearizations cancel by the lower block of $U B U^{-1}$. The factor $q_d^{-1}$ divides out the single upper digit in $(N_2\cap \mathsf K_l)/(N_2\cap \mathsf K_b)$. In particular the formula retains vanishing vectors, both canonical finite torus actions, and every midpoint refinement.

As $d$ varies, these automorphic values form a virtual Frobenius trace on a point.  For $w=\bar R,\bar Q$ the Schur expansion
\eqref{eq:even-nonmatching-46} expresses $T_C(w)^{-1}$ as a sum of $D_C(Z)$ for
$Z=(\Ad w^{-1}-1)Y$, with the bilinear trace phase of that formula; the scalar is
$\tr(T_C(w)^{-1})/q_d^{r(r-1)/2}$. One may use a $k$-linear section of the displayed
image, or sum over all $Y$ and divide by the size of its kernel; these spaces and dimensions are defined
over $k$.

The cubic unit $\bar R=g_{\bar Z}(\bar A)$ has three distinct conjugates: if it lay in $k$, $\bar A$
would satisfy a quadratic equation. Its normalized torus trace is one for every $d$. For the nonsplit
cubic the two nonidentity semilinear grades in $\End(k_d[C])$ form dual torus-stable
Lagrangians, on either of which $w-1$ acts invertibly by conjugation. The normalized torus therefore
acts by permutation in its Schrödinger model, with just the zero vector fixed. Its determinant is one by
odd order. In the split case, the three eigenvalues of \(\bar R\) remain distinct.
Its action on the lower-unipotent model constructed above
therefore fixes only the zero vector, giving the same normalized trace.

If the quadratic unit $\bar Q$ is scalar, its normalized operator is the identity. Otherwise it has
separate eigenvalues, and its normalized trace is $(-1)^d$: it is $-1$ on the nonsplit norm-one torus by
the rank-two calculation used in \eqref{eq:even-nonmatching-47}, and $+1$ on the split lower-unipotent
model with only zero fixed. Thus all scalar prefactors in these expansions have the form $c^d$.

The upper-line coefficient of each remaining $D_C(Z)$ vanishes off $k_d[C]+\mathfrak n_r(k_d)$; on this
direct sum it is the radical character times the trace phase in \eqref{eq:even-nonmatching-48}.
This follows from upper averaging and the displayed multiplication law, so holds equally for the split
case. After inserting the two Schur expansions, the summation domain is consequently given by fixed
$k$-linear constraints and the summands by fixed polynomial trace phases and radical characters.
For the last assertion the radical character is evaluated on $1+T^l y$ in the connected group of units
of the truncated étale algebra over $k$, with the ordinary trace removed. In a truncated power basis,
lift $y=\sum_i y_i\bar C^i$ to $\sum_i y_i C^i$, with the residue coefficients embedded as constants.
This is a single polynomial map over $k$, also after the algebra splits. The rank-one Lang sheaf of the
original character evaluates the label by norm pullback over each $k_d$, including when that
algebra splits. The endpoint labels are on units, so the unramified field rectifiers have value one
there, and their remaining norm-pulled values also have this property. The other phases are
Artin--Schreier traces.

The compact-support trace formula, including the powers $c^d$ above, now writes the automorphic factor
$a_d$ as $\sum_j n_j z_j^d$ with distinct nonzero $z_j$ and $n_j\in\mathbf Z$. This conclusion requires
no concentration or purity of the compactly supported cohomology.

The arithmetic central factor after unramified extension is
$a_{\rm W}^d$. Indeed unramified induction multiplies it by the product
of the $d$ unramified twist factors; its sign is one since the rank six
and the Swan $6h$ are even. The induction constant to the sixth power
is one. Both sides have modulus one for every $d$ by unitarity and
their functional equations. Thus $c_d=a_d/a_{\rm W}^d$ is an integral
virtual power sum of modulus one. For $d=2,3$, one input is a principal
series, so multiplicativity and the individual rank-two and rank-three
character-twist comparisons give $c_2=c_3=1$.
Lemma~\ref{lem:unit-power-sums} yields $c_1=c_2^2/c_3=1$, proving the
central factor identity. Euler and spectral factors follow as in the
preceding proposition.
\end{proof}

\subsection{Quadratic tests above the cubic break}

\subsubsection{Integral quadratic break}

\begin{corollary}[Quadratic tests of strictly higher integral break]
\label{cor:higher-integral-cubic-quadratic}
Let \(\pi\) be a positive scalar-minimal cubic supercuspidal,
with tame cubic inducing field \(E\), ordinary coefficient
\(\beta\), and cubic type label \(\zeta_3\).
The comparison holds for every quadratic supercuspidal
of integral break strictly greater than the break of \(\pi\).
\end{corollary}
\begin{proof}
Let \(h\) be the quadratic break. Write \(H\) for its ordinary coefficient and \(\Lambda\) for its field label,
as in Proposition~\ref{rev-period-prop-8}. In the case of a
scalar-dominant ramified type write
\(H=C+y\), \(\Lambda=\zeta_2(\chi\circ N_{E_2/F})\):
\(y\) and \(\zeta_2\) are the data of the minimal quadratic
type, and \(C\) is an ordinary coefficient of its scalar
twist \(\chi\) of Swan \(h\). For an unramified inducing field
take \(H\) to generate that field within its ordinary coset.

We use the higher quadratic calculation in the proof of
Proposition~\ref{prop:unramified-cubic-quadratic-unequal},
with \(Z=T^hH\) integral of unit determinant and \(A=T^h\beta\).
For a totally ramified cubic put \(s=\Sw_E(\xi)\), where \(\xi\)
is its inducing character, \(a=\lceil s/3\rceil\) and \(d=3a-s\).
The basis splitting the type chain has weights \(0,d,2d\)
in the powers of \(T^a\beta\). In passing to powers of \(A\)
the additional diagonal weights are \(0,h-a,2(h-a)\).
Thus every lower triangular factor in \(\mathsf K_l\),
\(l=\lceil h/2\rceil\), is carried into the ordinary
group: its chain grade is at least \(3l>s/2\). Consequently
the raw Whittaker expansion \eqref{rev-period-eq-5-3} holds there,
with its first-digit correction. The lower cubic companion
is congruent to \(J_3\) modulo \(T\) because \(h>s/3\).

For an unramified cubic the same facts were established in
the cited proposition. For a scalar-leading ramified test take the
weighted vector and ordinary/upper projection of
Proposition~\ref{rev-unr-scalar-dominant}. Its determinant cut
uses only these eigenlaws, and the ratio
\(f_A(Z)/Z^3\in1+T\OO_F[Z]\) centralizes and normalizes
both projectors, so it acts by the principal field value.
All the support, middle-digit and volume comparisons of the
higher quadratic calculation now apply. The two upper generic
characters are both \(\psi_h(\Tr Z)\).
Thus the automorphic central phase is
\begin{equation}\label{eq:higher-integral-cubic-native}
 \eps_F(\tau)^3\,
 \zeta_3\bigl(N_{E E_2/E}(H+\beta)\bigr)^{-1}
 \Lambda\bigl(N_{E E_2/E_2}(H+\beta)/H^3\bigr)^{-1}.
\end{equation}
The first norm is a scalar times a principal field unit, so no
choice of cubic field eigenline is involved.

First suppose the quadratic parameter is induced from
\(\eta\) over the unramified quadratic field \(K=E_2\).
By Mackey the tensor is induced from the rank-one product
on \(D=EK\). On this field the norm pullback of \(\eta\) has
strictly greater break than that of \(\xi\); the ordinary
coefficients relative to the trace-pulled character are
\(H\) and \(\beta\). Centre the Tate shell for the product at
\(H+\beta\) and that for the reference at \(H\).
Their middle integrals agree: on a middle unit
\(1+u\) for the higher character the lower character has
exact value \(\psi_D(\beta u)\), canceled by the difference
of centres. The resulting extra additive term is one since
\(\Tr_{D/E}\beta=2\beta=0\).
For the reference, the permutation representation of \(D/K\)
is tame with determinant one. Indeed the determinant is the
unramified sign of the cubic permutation representation over \(F\)
restricted to the unramified quadratic extension. Thus
\cite{DeligneHenniart} gives
\(\lambda(D/K)\eps_D(\eta\circ N_{D/K})=\eps_K(\eta)^3\).
Transitivity of induction restores \(\eps_F(\tau)^3\).
The cubic twist rectifier restricts to the cubic permutation
determinant on scalars; its value at \(N_{K/F}H\) is one
by even valuation. Its principal part is trivial. The quadratic
rectifier is also trivial on the principal ratio in
\eqref{eq:higher-integral-cubic-native}. The two Tate labels
therefore give that formula.

It remains to consider \(\tau=\tau_0\otimes(\chi\circ\det)\)
with \(\tau_0\) minimal ramified over \(E_2\).
Put \(D=EE_2\) and \(P=C+\beta+y\) in \(D\). On expanding
the high rank-two standard factor of \(\tau\),
\eqref{eq:higher-integral-cubic-native} becomes
\[
 \eps_F(\chi)^6\,
 \zeta_3(N_{D/E}P)^{-1}\zeta_2(N_{D/E_2}P)^{-1}
 \chi\bigl(N_{D/F}(P/C)\bigr)^{-1}
 \psi_F(\Tr_{E_2/F}y).
\]
The factor \(\eps_F(\chi)^6\) includes the scalar Tate phase at even conductor.

For the Weil side transfer \(\chi\) to the cubic field, replacing
\(\xi\) by \(\xi' =\xi(\chi\circ N_{E/F})\) of ordinary
coefficient \(C+\beta\). Its Swan is \(e(E/F)h\).
Over \(E\) use the minimal quadratic restriction proved in
Proposition~\ref{prop:lower-ramified-quadratic-cubic} and
Corollary~\ref{cor:lower-quadratic-unramified-cubic}, according
to the cubic field. Those single-block identifications are
independent of the source and the ordering of its break.
The high scalar standard formula over \(E\), followed by
induction, gives
\[
 \eps_F(\pi\otimes(\chi\circ\det))^2
 \zeta_2(N_{D/E_2}P)^{-1}
 \psi_F(\Tr_{E_2/F}y)\,
 \xi'\bigl(N_{D/E}(P/(C+\beta))\bigr)^{-1}.
\]
The possible uniformizer sign in the quadratic restriction has
even exponent \(v_D(P)=-2e(E/F)h\). The remaining norm
argument is principal.
To compare the two displays, the squared cubic standard factor is
\[
 \eps_F(\chi)^6\,
 \zeta_3(C+\beta)^{-2}
 \chi\bigl(N_{E/F}(1+\beta/C)\bigr)^{-2}.
\]
Indeed apply the same centred Tate translation on \(E\) to
\(\chi\circ N\) and \(\xi\); the linear additive term drops
out after squaring. Tame determinant stability identifies
\(\lambda(E/F)\eps_E(\chi\circ N)\) with
\(\eps_F(\chi)^3\) times the cubic permutation determinant
at \(C^{-1}\), also of square one. The difference between \(\xi\)
and \(\zeta_3\) at \(C+\beta\) is their ratio at the scalar
\(C\), likewise of square one. Norm transitivity now gives the
previous display. All Euler factors are one, and the tensor
has pure slope \(h\), giving the spectral exponent \(6h\).
\end{proof}

\subsubsection{Half-integral quadratic break}

\begin{lemma}[The arithmetic factor for a higher ramified quadratic test]
\label{lem:higher-ramified-cubic-arithmetic}
Let an essentially tame positive-depth cubic supercuspidal \(\pi\)
have field \(E\), ordinary coefficient \(H\), and type label
\(\zeta_3\). Let \(\tau\) be a scalar-minimal ramified quadratic
supercuspidal with type field \(E_2\), coefficient \(\beta\), label \(\zeta_2\), and odd Swan \(r\). Suppose that
\(r/2>h\), the break of \(\pi\). Write \(g(X)=N_{E_2/F}(X+\beta)\)
and \(f(X)=N_{E/F}(X+H)\). The central arithmetic phase for the
logarithmic character is
\[
 \eps_F(\tau)^3\,
 \zeta_2\!\left(f(\beta)/\beta^3\right)^{-1}
 \zeta_3\!\left(g(H)\right)^{-1}.
\]
The tensor Swan conductor is \(3r\).
\end{lemma}
\begin{proof}
Let \(V=\rec_{2,F}(\tau)\) and write the cubic parameter as
\(\Ind_{W_E}^{W_F}\xi\). Set \(D=EE_2\), \(e=e(E/F)\), and
\(\delta=\det\Ind_{W_E}^{W_F}1\). This last character is
unramified: inertia acts trivially in the unramified case and
through three-cycles in the tame ramified case.
The cubic rectifier is tame, and the determinant formula gives
\(\xi|_{F^\times}=\delta\,\zeta_3|_{F^\times}\).

For the restriction of \(V\) to \(E\), the quadratic type
has field \(D\), coefficient \(\beta\), and principal-unit label
\(\zeta_2\circ N_{D/E_2}\). This is
Proposition~\ref{prop:tamelabel} for the tame extension \(E/F\).
It applies also to \(r=1\), and its extra character is trivial on
principal units. The logarithmic trace character
uses the same differential, since \(dT/T=dz/z\) for \(T=A z^3\).

The ratio between the standard factors over \(E\) after and before
the twist by \(\xi\) is
\[
 \frac{\eps_E(V|_{W_E}\otimes\xi)}
      {\eps_E(V|_{W_E})}
 =\zeta_2\!\left(N_{D/E_2}(1+H/\beta)\right)^{-1}\,
    \xi\!\left(N_{D/E}(\beta+H)\right)^{-1}.
\]
Indeed, on the ordinary subgroup of the ramified quadratic type
twisting its label by \(\xi\circ\det\) replaces the coefficient
\(\beta\) by \(\beta+H\). With \(j=(er+1)/2\), the determinant
of any increment in the \(j\)-th chain radical has \(E\)-valuation
at least \(j>eh\), and its trace has valuation at least
\(\lceil j/2\rceil>eh/2\). Thus the quadratic determinant term is
invisible and the trace is in the ordinary range of \(\xi\).
The rank-two one-coset Godement--Jacquet calculation, as in the proof
of Theorem~\ref{thm:adjacent-ramified-quadratic-test}, now gives
the displayed quotient. The additive trace is unchanged since
\(2H=0\). The argument \(1+H/\beta\) is a principal unit, so
any unramified pullback sign cancels. Because every norm in the displayed quotient is the determinant of a multiplication map, the proof also covers an inseparable quadratic type field.

Induction cancels its constant in this quotient. The denominator
over \(F\) is \(\eps_F(V\otimes\Ind_{W_E}^{W_F}1)\);
it equals \(\eps_F(\tau)^2\eps_F(\tau\otimes\delta)\)
by \cite[Theorem~4.6]{DeligneHenniart}, since the rank-zero tame
difference \(\Ind_{W_E}^{W_F}1-2\mathbf 1-\delta\) has trivial
determinant. The two norms in the quotient are
\(f(\beta)/\beta^3\) and \(g(H)\). Since
\(g(H)/N_{E_2/F}(\beta)\) is a principal unit of \(E\), we obtain
\[
 \xi(g(H))=\zeta_3(g(H))\,\delta(N_{E_2/F}(\beta)).
\]
The norm has valuation \(-r\). The unramified twisting law at the
logarithmic additive character gives
\(\eps_F(\tau\otimes\delta)/\eps_F(\tau)=\delta(T)^r\);
the two signs cancel. The tensor has single break \(r/2\), since
the cubic parameter is trivial at that break and the quadratic
parameter has no invariants there.
\end{proof}

\begin{proposition}[A higher ramified quadratic test against a positive cubic stratum]
\label{prop:higher-ramified-quadratic-cubic}
Let the positive scalar-minimal cubic supercuspidal \(\pi\) have tame
central character and break \(h_3\). Let \(\tau\) be a scalar-minimal
ramified quadratic supercuspidal of Swan \(r=2a-1>2h_3\).
Then the automorphic and arithmetic factors agree. In terms of ordinary
coefficients \(\beta_i\), the polynomials
\(f_i(Z)=\det(Z+\beta_i)\), and the field labels \(\zeta_i\),
their logarithmic central phase is
\[
 \eps_F(\tau)^3\,
 \zeta_2\!\left(f_3(\beta_2)/\beta_2^3\right)^{-1}
 \zeta_3\!\left(f_2(\beta_3)\right)^{-1}.
\]
Their Swan conductor is \(3r\) and both Euler factors are one.
\end{proposition}
\begin{proof}
Write \(E=F[\beta_3]\), \(e=e(E/F)\), \(s=eh_3\),
\(j=\lfloor s/2\rfloor+1\), and \(A=\lceil j/e\rceil\).
We may take \(\Tr\beta_3=0\).
Indeed the central character is trivial on \(U_F^A\), where the
ordinary character gives \(v_F(\Tr\beta_3)\ge1-A\).
Adding this trace to \(\beta_3\) changes it by an element of
\(\pp_E^{1-j}\) and leaves the ordinary character, the field label and the field unchanged. The trace of a scalar in rank
three is the scalar. Put \(Y=T^a\beta_3\), \(X=T^a\beta_2\),
\(b=a-h_3>1/2\) and \(\psi_a=\psi_F(T^{-a}\cdot)\). Write
\[
 f(Z)=Z^3+dZ+c=\det(Z+Y),\qquad g(Z)=Z^2+pZ+n=\det(Z+X).
\]
Since \(X\) is a quadratic uniformizer,
\(v_F(n)=1\), \(v_F(p)\ge1\), and \(v_F(d)\ge\lceil2b\rceil\ge2\).
Put \(R=g(Y)\), \(S=f(X)\), and \(X'=X+p\). The ratios
\(R/n\) and \(S/X^3\) are principal units. In particular \(R\)
acts by the scalar \(\zeta_3(R)\) even on a cubic Heisenberg type.

We use the cubic cyclic basis \((1,Y,Y^2)\) for the Pa\v sk\=unas--Stevens function \(W\), with its generic character
for \(\psi_a\). Its weights \((0,eb,2eb)\) form a valuation basis
by minimality of the cubic stratum, as in the proof of
Proposition~\ref{prop:local-positive-cubic-tame-quadratic}.
The occurrence argument there applies with first vector \(1\).
The two successive subdiagonal entries of \(\beta_3\) are
\(T^{-a}\), so the character on the upper intersection is
indeed the one for \(\psi_a\).
For the two adjacent two-by-two blocks the restriction of \(W\)
to their respective mirabolic groups has support
\(N_3(1+\frP^j)\) intersected with the group; it takes
the ordinary trace character there, extended by left genericity.
Here \(\frP\) is the chain radical. Indeed the
mirabolic restriction of the type Bessel function is supported on
\((N_3\cap J)H^1\), for the group fixing the last covector and for
the group fixing the first vector
\cite[Corollary~4.8, Proposition~5.3(iv), Theorems~5.4, 5.6(ii) and 5.8]{PaSt08}.
In $E^\times(1+\frP^j)$ a field part in \(U_E^1(1+\frP^j)\)
can be absorbed into \(1+\frP^j\) by evaluating on the first
vector.

For the last covector \(\ell=[Y^2]\), if
\(\ell(M_z-I)=\ell({\varkappa}^{-1}-I)\) with \({\varkappa}\in1+\frP^j\)
and \(v_E(z-1)<j\), evaluate at \(Y^2/(z-1)\). The left side is
one while the right lies in \(T\OO_F\) by the valuation
basis. This also proves the required absorption on that group.
Upper elimination in either consecutive block now gives exactly
the lower representatives
\[
 H=\begin{pmatrix}z_1&0\\ z&x\end{pmatrix},\qquad
 z_1,x\in U_F^A,\quad z\in T^C\OO_F,\quad
 C=\lceil j/e-b\rceil .
\]
The eliminated upper entry has valuation at least \(\lceil j/e+b\rceil\),
so that its product with the lower entry has valuation at least
\(\lceil2j/e\rceil\). The original upper-left trace on this
representative is trivial and the lower-right ordinary trace for
\(\psi_a\) is \(dz\), by the companion matrix of \(Y\).

Pass to the cubic basis \((1,Y,R)\), using the vector
\(W'(G)=W(VGV^{-1})\), where
\[
 V=\begin{pmatrix}1&0&n\\0&1&p\\0&0&1\end{pmatrix}.
\]
For the quadratic vector take the type vector in the basis \((1,X)\)
with opposite generic character, which equals the original character
in residue characteristic two here. In the dual integral write
\(P(g_0)=\left(\begin{smallmatrix}0&0&1\\
(g_0)_{11}&(g_0)_{12}&0\\(g_0)_{21}&(g_0)_{22}&0\end{smallmatrix}\right)\).
In the shifted cubic basis multiplication by \(R\) satisfies
\[
 P(M_S^{-1})M_R=
 U=\begin{pmatrix}1&p&d+p^2\\0&1&0\\0&0&1\end{pmatrix},
\]
as follows from \(f=(Z+p)g+c+pn+(d+n+p^2)Z\).
Write \(n_2(u)=\left(\begin{smallmatrix}1&u\\0&1\end{smallmatrix}\right)\).
We use \(g_0=n_2(p)Hn_2(p)M_S^{-1}\) in the dual integral, modulo
the common left upper unipotent. The right field factors are
\(\zeta_3(R)^{-1}\zeta_2(S)^{-1}\). For the original integral use
\(g_0=H\). After the upper rows are removed, both cubic supports
are exactly the preceding set of \(H\)'s. More precisely
\(V\diag(H,1)V^{-1}\) contributes the upper column
\((1+H)(n,p)^t\) on the left. In
\(V\diag(1,n_2(p)Hn_2(p))UV^{-1}\)
the lower block is \(H\), and its left upper row is
\((0,n)+(p,d+n)H^{-1}\). These identities retain all
unipotent phases of the translated cubic test.

Set \(B=\lfloor a/2\rfloor\), \(D=\lceil a/2\rceil\), and put
\[
 y=z/x,\quad N_y=1+py+ny^2,\qquad
 t=z_1/(xN_y),\quad \omega=\omega_\tau.
\]
The original quadratic field element with the same last row as
\(H\) is \(u=x(1+yX')\); explicitly
\(HM_u^{-1}=n_2(tny)\diag(t,1)\).
The quadratic value at \(\diag(t,1)\) is supported
on \(U_F^D\) and there equals one. This follows either by the
last-row mirabolic restriction or from the rank-two inducing
character on \(1+\frP_2^a\). In the dual quadratic
function conjugated by \(n_2(p)\), the coefficient is
\(X+pI\) and the field labels interchange \(X,X'\); the value
at \(\diag(t,1)\) becomes \(\psi_a(p(t-1))\).
Indeed \(n_2(p)M_X n_2(p)=M_X+pI\).
On both sides the simultaneous domain is
\[
 x\in U_F^A,\qquad t\in U_F^D,\qquad
 v_F(y)\ge C,\qquad N_y\in U_F^A .
\]
Here \(A\le D\), \(C\le B\): for \(e=1\) we have \(s\le a-1\)
and \(b\ge1\), and for \(e=3\) we have \(s\le3a-2\),
\(j\le\lfloor3a/2\rfloor\), and \(b\ge2/3\).
Thus the \(y\)-domain contains \(T^B\OO_F\).
Conversely \(N_y\) a unit forces \(y\) integral, since for
\(v(y)<0\) the term \(ny^2\) dominates. On this domain all
pivots and determinants of \(H\) are units. The quotient Haar
measure is the same constant times \(dx\,dt\,dy\) on both
sides: the lower coordinates \((z_1,z,x)=(txN_y,xy,x)\) have
unit Jacobian. The dual right translation by \(M_S^{-1}\) and
conjugation by \(n_2(p)\) preserve the quotient Haar measure.

Combining the two upper-row formulas with the lower-block trace
and the complete quadratic labels, the two integrands, after
extracting the indicated field factors, are respectively
\begin{align*}
 &\omega(x)\zeta_2(1+yX')\,
       \psi_a\bigl(p(1+x)+ny(x+t)\bigr),\\
 &\omega(x)\zeta_2(1+yX)\,
       \psi_a\left(dxy+\frac{p+(d+n)y}{txN_y}+nty+p(t+1)\right).
\end{align*}
For \(x\in U_F^D\) the ordinary law gives
\(\omega(x)=\psi_a(p(x-1))\). For \(y\in T^B\OO_F\)
it gives
\(\zeta_2(1+yX')=1\) and
\(\zeta_2(1+yX)=\psi_a(p^2y)\), because
\(\Tr(XX')=0\) and \(\Tr(X^2)=p^2\).
These are valid also for an inseparable type field.

In the first integral, averaging over \(t\) forces
\(y\in T^B\OO_F\). The remaining \(y\)-integral forces
\(x+t\in T^D\OO_F\), hence \(x\in U_F^D\).
On these surviving subgroups the integrand is one.
For the second integral set \(L=(p+(d+n)y)/(xN_y)\), of valuation
at least one. At fixed \(x,y\), averaging over \(t\) forces
\(p+ny+L\in T^{B+1}\OO_F\) since
\(t^{-1}\equiv t\pmod {T^{2D}}\). This condition is stable
under varying \(x\) by \(U_F^D\). On each such coset, use
\(\omega(1+z)=\psi_a(pz)\) and average in \(x\): the resulting
condition is \(p+dxy+L/t\in T^{B+1}\OO_F\).
Since \(L/t\equiv L\pmod {T^{B+1}}\), subtraction forces
\(y(n+dx)\in T^{B+1}\OO_F\). Here \(v(n+dx)=1\), so
the integral over \(y\notin T^B\OO_F\) vanishes.

On the remaining full \(y\)-ball use its ordinary field character
and the congruence
\[
 \frac{p+(d+n)y}{N_y}\equiv p+(p^2+d+n)y\pmod {T^{a+1}} .
\]
The discarded terms have valuation at least \(2+2B\ge a+1\).
Thus the \(y\)-integral forces
\(p^2+nt+dx+(p^2+d+n)/(tx)\in T^{D+1}\OO_F\).
Here \(t\) may be replaced by one since every coefficient is in
\(T\OO_F\). Multiplication by \(x\) gives
\((x+1)[p^2+n+d(x+1)]\); the bracket has valuation one.
Hence \(x\in U_F^D\). On the surviving subgroups the second
integral has the same mass as the first and the residual phase is
\(\psi_a(p[x+t+1/(tx)])=\psi_a(p)\).

Finally \(R=T^{2a}f_2(\beta_3)\), \(S=T^{3a}f_3(\beta_2)\),
and \(v_F(\det M_S)=3\). Restoring the logarithmic additive
character cancels those central powers of \(T\) and gives exponent
\(3r(1/2-z)\) at spectral variable \(z\).
The remaining phase is
\(\zeta_3(f_2(\beta_3))^{-1}\zeta_2(f_3(\beta_2))^{-1}
\psi_F(\Tr\beta_2)\).
The rank-two one-coset formula gives
\(\eps_F(\tau)=\zeta_2(\beta_2)^{-1}
\psi_F(\Tr\beta_2)\), and the additive factor has
order dividing two. Lemma~\ref{lem:higher-ramified-cubic-arithmetic}
therefore identifies this phase with the arithmetic phase.
\end{proof}

\subsubsection{Completion of the pair comparison}

\begin{theorem}[Local factors of cubic by quadratic pairs]
\label{thm:local-cubic-quadratic-pairs}
Let $F$ have characteristic two. For every supercuspidal $\pi$ of
$\GL_3(F)$ and every supercuspidal $\tau$ of $\GL_2(F)$, the
Rankin--Selberg factors of $\pi^\vee\times\tau$ are the Weil factors of
$\rec_{3,F}(\pi)^\vee\otimes\rec_{2,F}(\tau)$.
\end{theorem}
\begin{proof}
Twisting $\pi$ and $\tau$ by the same character leaves both pairs unchanged.
On the pro-$2$ principal units cubing is an automorphism, so the
twist may be chosen to make the cubic central character tame.
Write $h$ and $t$ for the resulting cubic and quadratic breaks.
Proposition~\ref{prop:cubic-quadratic-conductors} gives the conductor
and both Euler factors. The remaining comparison is the central phase
for the fixed logarithmic character. Determinant covariance then
gives the assertion for every nontrivial additive character.

If $h=0$, use Proposition~\ref{prop:local-depthzero-cubic-quadratic}
and Corollary~\ref{cor:tame-cubic-positive-quadratic}.
For $0\le t<h$, Corollaries~\ref{cor:lower-quadratic-cubic-all}
and~\ref{cor:lower-quadratic-unramified-cubic} treat the two cubic
inducing fields. If $t>h>0$ is integral, use
Corollary~\ref{cor:higher-integral-cubic-quadratic}.
If $t>h>0$ is half-integral and nonintegral, the quadratic type is
ramified and scalar-minimal, since a base-field character has
integral break. Proposition~\ref{prop:higher-ramified-quadratic-cubic}
applies, using the contragredient cubic source where the product
is written without a dual.

It remains to consider $t=h>0$. A scalar-minimal totally ramified cubic
has break of denominator three, whereas $2t$ is an integer.
The cubic field is therefore unramified and its leading residue
has degree three. If the quadratic leading digit is scalar, choose a
base-field character with that digit and twist both representations to
remove it from the quadratic. For an unramified quadratic field the
norm induces the residue trace on this last unit quotient. A ramified
quadratic of integral break is already a scalar twist of a type of
smaller break. In either case the cubic leading residue changes by
a scalar and still has degree three. Apply
Corollary~\ref{cor:lower-quadratic-unramified-cubic}, which allows
this cubic central character. Otherwise the quadratic field is
unramified with leading residue of degree two. Its residue orbit
and the cubic one are disjoint since $k_2\cap k_3=k$.
Propositions~\ref{prop:unramified-cubic-quadratic-unequal}
and~\ref{prop:unramified-cubic-quadratic-even} give the odd and
even integral cases, respectively.
\end{proof}

\section{The lower-rank comparisons required in rank four}\runningguide{Part \thepart\quad\S\thesection\qquad The lower-rank comparisons required in rank four}
\label{sec:constituents}

\subsection{Two induced quadratic parameters}

We record a direct comparison from the two scalar functional
equations. A field in a simple type need not induce the associated
Weil representation. The next lemma requires induction on the
Weil side.

\begin{lemma}\label{lem:two-dihedral}
Let $\operatorname{char}F\ne2$. Suppose that $D,E$ are quadratic
extensions of $F$ and $\alpha,\beta$ are regular characters of
their multiplicative groups. Let $\pi_\alpha,\pi_\beta$ correspond
to the induced representations under the standard rank-two map.
The gamma factor of $\pi_\alpha\times\pi_\beta$ equals
\[
\begin{cases}
 \lambda_{J/F}\gamma_J(s,\Theta,\psi_J),
      &D\ne E,\quad J=DE,\quad
       \Theta=(\alpha\circ N_{J/D})(\beta\circ N_{J/E}),\\
 \lambda_{D/F}^2\gamma_D(s,\alpha\beta,\psi_D)
                   \gamma_D(s,\alpha\beta^\sigma,\psi_D),
      &D=E,\quad \sigma\ne 1\text{ in }\Gal(D/F).
\end{cases}
\]
\end{lemma}

\begin{proof}
Write $k=F$, writing $\beta'$ for the second inducing character.
The proof uses only the two scalar functional equations, the norm
on a separable quadratic extension and the equal-rank integral.
The calculation below also applies to $k$ of positive odd
characteristic. In the annular bound the derivative of the trace on
the norm-one conic has numerator of degree at most two. It is
nonzero, since the two poles of the parametrization are distinct
and the norm preimage is nonzero. Factoring that numerator gives
the same measure bound in either field characteristic.
\label{app:A2}

\phantomsection\label{calcs:A2.1}

Let $\sigma$ be the conjugation of $D/k$. Put
$\psi_L=\psi\circ\Tr_{L/k}$ and use $\lambda_{L/k}$ for the
induction constant of an extension $L/k$. For $D\ne E$ let $M$
be the third quadratic field in $J=DE$. The two claimed products
are the arithmetic factors by Mackey's formula.

\proofstep{1}{Local kernels normalized by scalar standards}\hypertarget{proofstep:7206865}{}  One can dispense with the oscillator normalization, an independent product-kernel theorem and pair stability. We give details since using the product identity only for supercuspidals would not permit the final calibration. Work first with unitary characters and include the auxiliary character \(1\) on either field, represented on the linear side by the unitary principal series \(1\boxplus\kappa_{D/k}\) or \(1\boxplus\kappa_{E/k}\). All multiplicative measures below are \(dx/|x|\) for self-dual additive measures, with quotient measures on norm fibres.

Write \(a(x)=\diag(x,1)\), \(w=\left(\begin{smallmatrix}0&1\\-1&0\end{smallmatrix}\right)\). For \(\phi(x)=W(a(x))\) smooth of compact support in \(k^\times\), the Weyl action is
\begin{equation*}
\fitmath{.987\linewidth}{W(a(x)w)=\int j_\alpha(xu)\,\omega_\alpha(u)^{-1}\phi(u)\,d^\times u,\qquad
 j_\alpha(x)=\lambda_{D/k}|x|^{1/2}
          \int_{Nv=x}\alpha(v)\psi_D(v)\,d^1v ,}
\end{equation*}
where \(\omega_\alpha=\alpha|_{k^\times}\kappa_{D/k}\). Compactly supported Kirillov functions used here exist directly by translating a vector nonzero at 1 and using Fourier projection by the upper unipotent. To prove the action, integrate the kernel against
\((\omega_\alpha\mu)^{-1}(x)|x|^{1/2-s}\) for every unitary \(\mu\). By the annular bound below this is absolutely convergent after the fibre integration for \(7/8<\Re s<1\). On each shell the norm substitution gives the Tate integral of \(\alpha^\sigma\mu_D\) in the inverse-character convention since
\(\alpha(v)\omega_\alpha(Nv)^{-1}=\alpha^\sigma(v)^{-1}\).
Induction and the rank-two scalar standards give \(\gamma(s,\pi_\alpha\mu,\psi)\), also at \(\alpha=1\) by multiplicativity. Thus the proposed Weyl action has exactly the Mellin transform of the actual one by the rank-two by one functional equation. Indeed
\(\widetilde W(a(x))=\omega_\alpha(-x^{-1})W(a(-x)w)\), and the resulting \(\mu(-1)\) is the JPSS sign. This argument can also be read coefficientwise on valuation shells. The actual Mellin series starts at bounded absolute value by smoothness, and its expansion continues to this strip since the dual Euler denominators for these unitary inputs converge for \(\Re(1-s)>0\). Mellin uniqueness on the shells proves the formula. For \(\bar\psi\) the kernel is multiplied by \(\omega_\alpha(-1)\) by changing \(v\) to \(-v\) and scaling the induction constant.

Here is the equal-rank integral giving the product of the two kernels. We use opposite Whittaker characters and let \(\Omega=\omega_\alpha\omega_{\beta'}\). On the full-measure chart
\(g=z a(x)\left(\begin{smallmatrix}1&0\\ b&1\end{smallmatrix}\right)\)
the quotient measure is a fixed multiple of
\(|x|^{-1}d^\times x\,d^\times z\,db\), by the ordinary matrix Jacobian. Take the Schwartz function \(\Phi_i(y,t)=\eta_i(y)f(t)\) where \(\eta_i\) is the probability density of \(\pp^i\). Choose \(f\) and its Fourier transform supported on compact annuli with the Tate integral of \(f\) against \(\Omega\) not identically zero. For instance take the angular character \(\Omega^{-1}\) on units and, when unramified, subtract its translate to the next shell with equal additive mass. For large \(i\) the direct integral is the product
\begin{equation*}
\fitmath{.987\linewidth}{\int\phi_1(u)\phi_2(u)|u|^{s-1}d^\times u\,
   \int f(z)\Omega(z)|z|^{2s-1}d^\times z .}
\end{equation*}
Indeed \(\eta_i(zb)\) forces right invariance and its \(b\)-integral is \(|z|^{-1}\). Choose a nonzero first integral. In the dual, using the positive Fourier transform, one has
\begin{equation*}
\fitmath{.987\linewidth}{\widetilde W_i(g)=\omega_i(-1/(zx))\,
     W_i(a(-x)w n(-b)),\qquad
 \widehat\Phi_i(zb,z)=\widehat\eta_i(zb)\widehat f(z).}
\end{equation*}
Here the subscript on \(W\) indexes the two representations. Insert the Weyl action with variables \(u,v\); the opposite phases give \(\psi(b(v-u))\). The \(b\)-integral is \(|z|^{-1}\eta_i((v-u)/z)\), an approximate identity in additive \(v\). In the limit it sets \(v=u\) and contributes \(|u|^{-1}\) relative to \(d^\times v\). The exchange is justified for \(7/8<\Re s<1\) by the kernel bounds below. The two Kirillov variables and \(z\) range over fixed compact annuli, the approximate identity has mass one, and the remaining radial \(x\)-bound is \(O(|x|^{1-\Re s})\) near zero and \(O(|x|^{3/4-\Re s})\) near infinity. For fixed \(i\) the \(b\)-range is compact, so the same estimates justify the initial integrations.

Changing \(-xu\) to the new \(x\) recovers the first direct integral exactly. The ratio of the \(z\)-integrals is the Tate factor at \(2s-1\) for \(\Omega\). Consequently the pair gamma factor, up to the separate central sign conventions at \(-1\), is
\begin{equation*}
\fitmath{.987\linewidth}{\int j_\alpha(x)j_{\beta'}(x)\Omega(x)^{-1}|x|^{-s}d^\times x
 \ \cdot\
 \int\psi(c)\Omega(c)^{-1}|c|^{2(1-s)}d^\times c .}
\end{equation*}
Replacing \(\psi(c)\) by \(\psi(-c)\) costs only \(\Omega(-1)\), as in the common-field calculation below. Each possible sign here is a product of a factor for each input separately. No assumption about the desired pair identity has been used.

A radial cutoff in the common-field calculation can be inserted before changing variables. For unitary characters \(j_D(x)=O(|x|^{1/2})\) near zero and \(j_D(x)=O(|x|^{3/8})\) at infinity. To see the second bound write a norm preimage as \(\lambda h\) with \(h\) in a compact annulus and \(|\lambda|\asymp |x|^{1/2}\). On two compact charts of \(D^1\) use \(u(v)=(v+b)/(v+\bar b)\) and \(v\mapsto1/v\), \(b\notin k\). The derivative of \(\Tr(h u(v))\) has a nonzero numerator of degree at most two and its coefficient norm is bounded below uniformly in \(h\). Thus the locus where its size is at most \(\epsilon\) has measure \(O(\epsilon^{1/2})\). On balls of radius a sufficiently small multiple of \(|\lambda|^{-1/2}\), the quadratic Taylor error is invisible to \(\psi_k\); outside that locus for \(\epsilon\asymp|\lambda|^{-1/2}\), the linear integral is zero. This gives \(O(|\lambda|^{-1/4})\) inside the orbital integral. Consequently the \(x\)-Mellin integral is absolutely convergent for \(3/4<\mathrm{Re}\,s<1\). With the cutoff on \(t=c^2x\) radial, angular integration in \(c\) vanishes for sufficiently large \(|c|\) uniformly in \(x,t\), and the shells at zero are summable. This justifies the additional cutoff and its removal before continuation.

\proofstep{2}{Equal-norm kernels for distinct fields}\hypertarget{proofstep:7213369}{} Suppose first that the quadratic fields \(D\) and \(E\) are distinct.  The two kernels impose \(N_Du=N_Ev=x\). Let \(\kappa\) be the nonidentity element over \(M\), \(d=\Tr_D u+\Tr_E v\), and \(z_0=(u+v)/d\) for \(d\ne0\). Then \(\Tr_{J/M}z_0=1,\ u=dN_{J/D}z_0,\ v=dN_{J/E}z_0\). Indeed \(N_{J/D}(u+v)=u^2+u\Tr_Ev+x=ud\), and the other norm is \(vd\). The norm maps identify \(J^\times/M^\times\) with the equal-norm group modulo diagonal \(k^\times\). The kernel assertion follows since \(N_{J/D}z=N_{J/E}z\) forces \(z=\kappa z\). When \(d=0\), \(N_{J/D}(u+v)=0\) gives \(u=-v\in k^\times\), the image of the trace-zero \(M\)-line. The continuous bijection from the compact projective line is an isomorphism of topological groups. Haar measure on the open chart is \(d^\times d\) times the quotient Haar measure, up to a field-dependent scalar.

Put \(\rho=\alpha|_{k^\times}\beta'|_{k^\times}\) and let \(\delta_M\) be the quadratic character of \(M/k\). Thus \(\Omega=\rho\delta_M\). Substituting \(u,v\) gives the projective weight \((\Theta^\kappa)^{-1}(z_0)|z_0|_J^{1-s}\) and a scalar integral of \(\rho^{-1}(d)|d|^{2(1-s)}\psi_k(d)\). The other scalar integral has integrand \((\rho\delta_M)^{-1}(c)|c|^{2(1-s)}\psi_k(-c)\) against \(d^\times c\). Thus its Tate gamma parameter is \(\rho\delta_M\), whereas the character in the integrand is the inverse. This distinction matters for nonquadratic central characters. Local abelian epsilon induction at \(2s-1\) combines their Tate gamma factors into that of \(\rho\circ N_{M/k}\) over \(M\), up to a field constant and a character value at \(-1\). Now \(z=y z_0\), \(y\in M^\times\), has \(\Tr_{J/M}z=y\), \(|y|_J=|y|_M^2\) and \(\Theta^\kappa(y)=\rho(N_{M/k}y)\). Integration in \(y,[z_0]\) is thus the Tate integral on \(J\). Conjugation by \(\kappa\) preserves that integral.

To justify the unfolding, remove absolute-value twists and take \(1/2<\mathrm{Re}\,s<1\). The cutoffs in \(c,d\), with \([z_0]\) fixed, depend only on valuations. On averaging over units, a ramified character contributes a single nonzero shell. For an unramified character, the nonzero shell integrals have an absolutely summable geometric tail towards zero. The absolute value of the sum after the angular integrals is therefore bounded uniformly by a constant times \(|z_0|_J^{1-\mathrm{Re}\,s}\). Near the deleted projective line this is comparable to \(|w|_M^{-2(1-\mathrm{Re}\,s)}\) in a local coordinate \(w\), since the trace has a simple zero. The bound is integrable. The same estimate with a radial cutoff on \(z\) justifies reassembling the Tate integral, and meromorphic continuation gives the identity for all \(s\).

\proofstep{3}{Split kernels for a common field}\hypertarget{proofstep:7216033}{} Suppose now that \(D=E\).  One may use the split algebras \(J=D\times D,\ M=k\times k\); the two characters on \(J\) are \(\alpha\beta'\) and \(\alpha{\beta'}^\sigma\). More explicitly, \(U=z_1z_2,\ V=z_1\bar z_2\) have equal norm and \(\Tr U+\Tr V=(\Tr z_1)(\Tr z_2)\). For \(S=\Tr U+\Tr V\ne0\), choose \(m_1m_2=S\); then \(z_1=(U+V)/m_2,\ z_2=U/z_1\). In the Mellin integral the change \(U=-cu,\ V=-cv\) gives the split norm-orbit kernel \(\int_{k^\times}\psi_k(w+S/w)\,d^\times w\), by \(w=-c\); constant signs are as above. For clarity, the homomorphism
\((z_1,z_2)\mapsto(U,V)\) maps onto the equal-norm group:
\(U/V=z_2/\bar z_2\) is solvable by Hilbert 90, and then
\(z_1=U/z_2\). Its kernel consists of \((t,t^{-1})\) for
\(t\in k^\times\). Off \(S=0\), \(w=\Tr z_1\) is a coordinate
on this fibre with Haar measure \(d^\times w\), up to a fixed
measure constant, and \(\Tr z_2=S/w\). The factor
\(\rho(c)^{-1}\) cancels the character from the simultaneous
rescaling up to a value at \(-1\). Since \(NU=NV\), the
remaining multiplicative weight is
\[
 \frac{\alpha(U)\beta'(V)}{\rho(NU)}|NU|^{1-s}
 =\frac{|z_1 z_2|_D^{1-s}}
 {(\alpha\beta')^\sigma(z_1)
  (\alpha{\beta'}^\sigma)^\sigma(z_2)} .
\]
Thus disintegration and simultaneous conjugation give the
two Tate integrals. For rigor first keep \(|NU|\) in a compact annulus and bound \(|z_i|\) from above and below. The resulting truncated \(w\)-integral is \(O(1+|\log|S||)\), uniformly on the annulus: angular integration vanishes for \(|w|\) sufficiently large and for \(|w|\) sufficiently small compared with \(|S|\). This bound is locally integrable. On a chart of a quadratic norm-one fibre the numerator of \(\Tr U+\Tr V\) has degree at most two and is nonzero as a polynomial; factoring it bounds its small-value measure by \(O(\epsilon^{1/2})\), uniformly on compact annuli. Finally the angular integral on each \(z_i\) vanishes on sufficiently large shells, and the small shells are summable for \(\mathrm{Re}\,s<1\). This also covers an unramified product character.

\proofstep{4}{Calibrating gamma factors by scalar standards}\hypertarget{proofstep:7217415}{}  Denote the ratio of compact to arithmetic gamma factors by \(R(\alpha,\beta')\). In either calculation it is a field and measure constant times separate character factors, so
\(R(\alpha,\beta')R(1,1)=R(\alpha,1)R(1,\beta').\)
Indeed norm-fibre disintegration uses only character-independent Haar constants, additive induction only fixed extension constants, and every remaining sign involves evaluations at \(-1\) of the two characters, their restrictions or their product. The integrals and changes of variables just proved also hold at the three auxiliary pairs, even for unramified product characters. At each of those pairs the parameter from a trivial inducing character is \(1\oplus\kappa\). Multiplicativity and only the scalar standards give \(R=1\). This fixes every sign at the original pair, without assuming a separate stability theorem for pairs. For unitary supercuspidal pairs the possible Euler poles in the variable \(s\) and in the dual variable \(1-s\) lie on disjoint vertical lines; the normalized Euler polynomials follow individually from the gamma identity. Alternatively, for the unequal-break applications below both Euler factors are one. The proof uses only local Tate theory, the scalar matches and the compact JPSS functional equations and multiplicativity.

\end{proof}

\subsection{The other quadratic pairs over fields of characteristic zero}\label{sec:qpair-mixed}
Write the pair as $\pi_1\times\pi_2^\vee$ when measuring its
distance. The representation on the Weil side of a compact
quadratic type need not be induced by its coefficient field.
We treat the remaining cases by their ordinary characters.

\begin{lemma}[Finite sums for ramified quadratic pairs]\label{calcs:A2.2}
For two ramified quadratic types of common odd Swan conductor \(m=2a-1\), let \(d\) be their companion distance. If \(2\le d\le a+1\), the pair Euler factor is one, the epsilon exponent for the conductor-one additive character is \(4a-d\), and the centred factor is the product of the two field evaluations and the normalized finite sum given below. The calculation applies also when the two quadratic fields are isomorphic.
\end{lemma}
\begin{proof}
Let \(k\) be a dyadic local field, \(q_0\) its residue cardinality, and \(\psi\) trivial on \(\pp_k\) and nontrivial on \(\OO_k\). We use the common odd Swan \(m=2a-1\) and the companion notation of the equal-rank calculation above. Thus \(X=\varpi^a x,\ Z=-\varpi^a y\) are ramified uniformizers, \(G_X,G_Z\) their multiplication matrices, \(E_X=k[X], E_Z=k[Z]\), and the two extended type characters are \(\Lambda_x,\Lambda_y\). Put \(l=p_Z-p_X,\ M=n_Z-n_X,\ e=M+lX,\ e'=M+lZ\). Write \(B(c+bX)=b\), \(\bar e\) for the quadratic conjugate, and \(\phi(t)=\psi(\varpi^{-a}t)\). Norm expressions involving \(x+y\) below are norms in the tensor product of the two quadratic algebras. This convention also covers isomorphic fields.

Suppose \(2\le d=v_{E_X}(e)\le a+1\), and put \(n=d-2,\ r=a-n\). For \(u=c+bX\in U_{E_X}^r\), set \(s(u)=c+b(Z+l)\) and
\(S(u)=B(e(u-1))+b B(X\bar e/u)\).
With the notation \(w=\varepsilon(1/2)\), the complete compact answer is
\begin{equation*}
\fitmath{.987\linewidth}{\begin{aligned}
G&=q_0^{-n/2}\sum_{u\in U_{E_X}^r/U_{E_X}^a}
 \frac{\phi(S(u))}{\Lambda_x(u)\Lambda_y(s(u))},\\
w(\pi_x\times\pi_y)
 &=\frac{\psi(2\Tr x+2\Tr y)}
 {\Lambda_x(N_{E_Z/k}(x+y))\Lambda_y(N_{E_X/k}(x+y))}\,G,\\
L(s,\pi_x\times\pi_y)&=1,\qquad
\eps(s,\pi_x\times\pi_y,\psi)
=w(\pi_x\times\pi_y)q_0^{(4a-d)(1/2-s)} .
\end{aligned}}
\end{equation*}
\proofstep{1}{Support and the endpoint \(d=2\)}\hypertarget{proofstep:7223483}{}
Write \(P_X(t)\) for multiplication by \(t\),
\(J=1+\frP^a\), \(n(v)=I+vE_{12}\),
\(j=\lfloor a/2\rfloor,\ \ell=\lceil a/2\rceil\).
For the character \(\phi\), take the row test
\[
 \Phi(e_2^t+(v_1,v_2))
   =\mathbf1_{\pp^j\oplus\pp^\ell}(v_1,v_2)\phi(-Mv_1-lv_2).
\]
On the first Whittaker support \(NP_X(E_X^\times)J\), this
row condition cuts out \(NJ\). Indeed \(J\) preserves the row
coset, and the last row \((b,c-bp_X)\) of \(P_X(c+bX)\)
lies in it precisely for \(c+bX\in U_{E_X}^a\).
On \(k_0\in J\) the two ordinary phases add to
\(\operatorname{tr}((G_X-G_Z)(k_0-I))=Mv_1+lv_2\),
so the direct integral is the volume of \((N\cap J)\backslash J\).

In the dual integral use the original Whittaker functions at
\(g\), the Fourier test at \((g^{-1}e_1)^t\), and the weight
\(|\det g|^{s-1}\). In the basis \((1,X)\) the Fourier transform is
\[
 \widehat\Phi([t]_X^t)=q_0\,\phi(B(t))
                      \mathbf1_{e+\pp_{E_X}^{a+2}}(t).
\]
Indeed \(\phi\) has conductor ideal \(\pp^{a+1}\).
The two annihilator exponents are \(a+1-j,a+1-\ell\),
and the self-dual volume is \(q_0^{a+1-j-\ell}=q_0\).
For \(g\in NP_X(w)J\) the column is \([w^{-1}]_X\) up to
a relative error of grade \(a\). Since \(d\ge2\), the Fourier
cut is exactly \(w^{-1}\in e+\pp_{E_X}^{a+2}=eU_{E_X}^r\).
The field normalizes \(J\), so the cells are \(NJ P_X(eu)^{-1}\).
They have the original quotient volume by right invariance and
are distinct modulo \(U_{E_X}^a=E_X^\times\cap NJ\) by the row
calculation. At \(d=2\) one has \(r=a\), giving just one cell.

Every cell is in the support of the second genuine Whittaker function. Indeed \(P_X(e)n(-l)=P_Z(e')\). If \([z]_X\) denotes the coordinate column of \(z\), then
\begin{equation*}
\fitmath{.987\linewidth}{R(u)=n(l)P_X(u)^{-1} n(-l)P_Z(s(u))
=I+b\,n(l)P_X(u)^{-1}[-\bar e]_X e_2^t\in J.}
\end{equation*}
The excess has chain grade at least \(2\lfloor r/2\rfloor+d-1\ge a\). Thus at \(k_0P_X(eu)^{-1}\), \(k_0\in J\), the second vector can be evaluated using the left factor \(n(-l)\), the ordinary factor \(n(l)k_0n(-l)R(u)\), and the field factor \(P_Z(e's(u))^{-1}\). The second ordinary character has coefficient \(-G_Z\)
for \(\phi\). Since \(e_2^tG_Zn(l)=e_2^tG_X\), the total
phase at \(k_0=I\), before the field labels, is
\[
 B(eu)+l-\operatorname{tr}(G_Z(R(u)-I))
   = B(eu)+l+bB(X\bar e/u)=2l+S(u).
\]
Here \(l\) comes from the left factor \(n(-l)\) in the second
Whittaker function. For general \(k_0\) put \(A=(l,M-lp_X)\).
The change of ordinary phase is \(A(k_0-I)e_1\), since
\(G_X-n(-l)G_Zn(l)=e_1 A\) and the cross term involving
\(R(u)-I\) has grade at least \(2a+1\).
The Fourier change is \(A(k_0^{-1}-I)e_1\), since
\(e_2^tP_X(e)=A\) and the omitted product involving \(eu-e\)
has field grade at least \(2a+2\).
Their sum vanishes modulo \(\pp^{a+1}\), as \(A\in\pp^{\oplus2}\)
and \(k_0+k_0^{-1}-2I=(k_0-I)^2k_0^{-1}\in\frP^{2a}\).
Thus the integral on each cell is independent of its representative.

The determinant valuation on this inverse cell is \(-d\).
Returning from \(\phi\) to \(\psi\) multiplies the answer by
\(\omega_{\pi_x}(\varpi^{2a})\omega_{\pi_y}(\varpi^{2a})
 q_0^{4a(1/2-s)}\). The functional-equation sign
\(\omega_{\pi_y}(-1)\) therefore converts the two inverse
field evaluations at \(e,e'\) to those at
\(\varpi^{-2a}e,-\varpi^{-2a}e'\), respectively.
These are the two displayed norms, and
\(\phi(2l)=\psi(2\Tr x+2\Tr y)\).
The remaining power is
\[
 q_0\,q_0^{d(s-1)}q_0^{4a(1/2-s)}
    =q_0^{-n/2}q_0^{(4a-d)(1/2-s)} .
\]
The functional equation makes this monomial times the finite
sum nonzero. For unitary data the Whittaker supports are compact
modulo \(N\) and the centre. The only possible denominator of
a direct integral comes from the central tail, with ratio
\((\omega_{\pi_x}\omega_{\pi_y})(\varpi)q_0^{-2s}\).
Thus Euler poles on the direct and dual sides lie respectively
on \(\Re s=0\) and \(\Re s=1\). They cannot cancel in the
monomial. Absolute-value twists give the general case.

For unequal half-integral depths the same support uses the higher type alone. On the lower type of Swan \(2a'-1<2a-1\) conjugating the lower entry back to its basis adds \(a-a'\) to \(\lfloor a/2\rfloor\), and its required bound is \(\lfloor a'/2\rfloor\). Diagonal increments have order \(\ge\lceil a/2\rceil\); the upper entry times a diagonal increment has order \(\ge a+1\) before scaling back. Thus the lower ordinary phase agrees, including at \(a'=1\). Only the endpoint in the genuine lower field is needed.
\end{proof}

\begin{lemma}[Quadratic pairs on a common inducing group]\label{calcs:A2.3}
For ramified quadratic types of common odd Swan conductor \(m=2a-1\), companion distance \(d\ge a+2\), including infinite distance, gives a common inducing group. If \(E\) is the common field and \(\Theta\) the product of the field labels, the pair gamma factor is the corresponding Tate factor over \(E\), with the central sign and trace normalization given below. Its epsilon exponent is \(2a-2+a_E(\Theta)\); an unramified \(\Theta\) retains its Tate Euler factor.
\end{lemma}
\begin{proof}
If \(d\ge a+2\), including \(d=\infty\), the change of companion satisfies \(G_Z-G_X\in\frP^{d-1}\). Both fields give the same subgroup \(E_X^\times J=E_Z^\times J\). The two uniformizer matrices differ multiplicatively by \(1+\frP^{d-2}\). For unit multipliers the difference \(b(G_Z-G_X)\), \(b\in\OO_k\), lies in \(\frP^a\). On \(J\) the ordinary characters are opposite. We may therefore use the common signed generator \(X\) for both types and retain their characters on the common group. Write \(E=E_X\) and \(\Theta=(\Lambda_x\Lambda_y)|_{E^\times}\). This character is trivial on \(U_E^a\). Write \(B(c+bX)=b\) as above. Then
\begin{equation*}
\fitmath{.987\linewidth}{\gamma_k(s,\pi_x\times\pi_y,\psi)
=\omega_{\pi_y}(-1)\,
 \gamma_E\!\left(s,\Theta,\,
 t\longmapsto\psi\bigl(\varpi^a B(t)\bigr)\right).}
\end{equation*}
To see the normalization, in the row test above put \(M=l=0\) after choosing the common generator. At the Fourier character \(\phi\), the original integral is the previous volume. Its dual, divided by that volume and including the functional-equation sign, is
\(\omega_{\pi_y}(-1)q_0\sum_t\Theta(t)^{-1}\phi(B(t))|t|_E^{1-s}\), over nonzero elements of \(\pp_E^{a+2}\) modulo \(U_E^a\). Indeed \(B\bigl(t\,[(k_0^{-1}-I)e_1]_E\bigr)\in\pp^{a+1}\) on these cells, where a coordinate column in brackets is read as an element of \(E\). This is Tate's functional equation for \(\mathbf1_{1+\pp_E^a}\). The additive character \(\phi\circ B\) has conductor ideal \(\pp_E^{2a+2}\), the dual lattice is \(\pp_E^{a+2}\), and the additive volume of \(\pp_E^a\) is \(q_0\). Restoring \(\psi\) on the pair multiplies the factor by
\(\Theta(\varpi^{2a})q_0^{4a(1/2-s)}\).
This is exactly the change of Tate character by
\(\varpi^{2a}\in E^\times\), taking \(\phi(B(t))\) to
\(\psi(\varpi^a B(t))\).
When \(E/k\) is separable, with conjugate \(x'\) of \(x\),
one has \(\varpi^a B(t)=\Tr_{E/k}(t/(x-x'))\).
The coefficient formula itself needs no separability. In particular the epsilon exponent for the level-one \(\psi\) is \(2a-2+a_E(\Theta)\), with \(a_E(\mathbf1)=0\). An unramified \(\Theta\) retains its Tate Euler factor. Thus the individual polynomial resultant no longer determines the answer in this range.
\end{proof}

\begin{proposition}[The signed quadratic comparison over a square residue field]\label{calcs:A2.4}
Take \(k=K\) unramified quadratic over a dyadic field, so \(q_0\) is a square. Let \(R,T\) be the rank-two parameters of the preceding types under the local rank-two correspondence. Then \(\gamma_k(s,\pi_x\times\pi_y,\psi)=\gamma_k(s,R\otimes T,\psi)\) for every pair of twist-minimal ramified types of the same odd Swan. In particular this holds when their normalized squared residues agree, both inputs are primitive, and their signed compact coefficients coincide. The argument also proves the formula for any common scalar redistribution between the two inputs by the determinant twist law.
\end{proposition}
\begin{proof}
\proofstep{1}{Odd-degree descent of the finite sum}\hypertarget{proofstep:7228538}{}  Each odd-Swan input restricts irreducibly to wild inertia.
Otherwise inertia preserves the two distinct wild lines, since
tame inertia has odd order in every finite quotient. In the scalar
wild case inertia is abelian on the representation since its
quotient by scalars is cyclic. In either case irreducibility
would require two inertia lines exchanged by Frobenius, yielding
an unramified quadratic self-twist, impossible at odd Swan.

For a primitive input the projective wild image is a Klein
four-group. Indeed it is a finite \(2\)-group with a central
involution and thus preserves the unordered pair of fixed points
of that involution. Its subgroup fixing both points is cyclic
and has index two, since a cyclic image would contradict wild
irreducibility. The other elements interchange the points and
are involutions. If the cyclic subgroup had order greater than
two it would be characteristic, so the full Weil group would
preserve the pair. Thus there are three involutions. Their
Weil orbit is transitive since a fixed involution would again
give an invariant pair. The action factors through the tame
quotient. Tame inertia acts through a group of order one or
three, and Frobenius commutes with this image because
\(q_0\equiv1\bmod3\). The transitive action is therefore
cyclic of order three. Its projective kernel is the Klein
four-group itself: in coordinates with generators
\(z\mapsto-z,\ z\mapsto1/z\), their common centralizer
consists of \(z\mapsto\pm z,\ \pm1/z\). In particular the
projective group is tetrahedral. Over the corresponding cubic field
the two fixed points of an involution give a system of
imprimitivity, and the restriction is still irreducible
by the wild subgroup.

Let \(C\) be the compositum of the cubic fields needed for
the two inputs. Its degree \(N\) is \(1,3\), or \(9\),
and its Galois group is abelian. Write \(i=e(C/k)\),
\(f=f(C/k)\). Already induced inputs remain dihedral since
the restriction still contains wild inertia and the inducing
quadratic field is disjoint from \(C\).
Proposition~\ref{prop:tamelabel} at each cyclic cubic step
gives the genuine compact characters by norm pullback with
the same coefficients \(x,y\). The pair identity over \(C\)
is Lemma~\ref{lem:two-dihedral}, including tame twists.

For \(2\le d\le a+1\), let \(a_C=ia-(i-1)/2\), \(b_0=\varpi_C^{a_C}/\varpi^a\). Then \(X_C=b_0X,\ Z_C=b_0Z,\ l_C=b_0l,\ e_C=b_0^2e\). In particular \(d_C-2=i(d-2)\), \(r_C=ir-(i-1)/2\). The assignment \(u\mapsto s(u)\) extends by scalars when written in the original basis, and \(S_C(u)=b_0 S(u)\). Thus the additive character in the lifted sum is the trace pullback and the expression on each cell is Galois invariant under simultaneous transport of the cell. The fixed classes in \(U_{E_XC}^{r_C}/U_{E_XC}^{a_C}\) are exactly \(U_{E_X}^r/U_{E_X}^a\). Indeed \(H^1(\Gal(C/k),U_{E_XC}^{a_C})=0\) since this abelian pro-\(2\) group admits unique division by \(N\). The intersections with \(E_X\) have depths \(\lceil r_C/i\rceil=r\) and \(\lceil a_C/i\rceil=a\). Every fixed summand is the \(N\)-th power of its value over \(k\), including its field-character factors. Every other orbit has cardinality divisible by three. Since \(q_C^{-(d_C-2)/2}=q_0^{-N(d-2)/2}\), the orbit count and the Frobenius map in characteristic three give
\(G_C\equiv G_k^N\pmod{3}\) in the ring described below.

For both sums in Lemma~\ref{calcs:A2.2}, \(r\ge1\) in the
respective field. Thus \(u=c+bX\) has \(c\equiv1\pmod{\pp_k}\)
and \(b\) integral, by parity of valuations. Since \(l\in\pp_k\),
also \(s(u)=c+b(Z+l)\in U_{E_Z}^1\). Both field characters
are therefore evaluated on principal units, and the additive
phases likewise have \(2\)-power order. Both residue cardinalities
are squares. Consequently the sums belong to \(A[1/2]\), where
\(A=\mathbf Z[\zeta]\) for a common root of unity \(\zeta\) of
sufficiently large \(2\)-power order \(2D\). Unramified twists
making the types unitary do not affect either sum. The unitary
functional equation and the displayed prefactor of absolute
value one then give \(G\overline G=1\) for each sum.

In \(A\), \(P=1-\zeta\) is prime since \(A/(P)=\mathbf F_2\),
and \(\overline P\) is associate to \(P\).
Indeed \(X^D+1\) is the minimal polynomial by Eisenstein after
translation. Its value at one gives
\(2=\prod_{1\le j<2D,\ j\ \mathrm{odd}}(1-\zeta^j)\).
Every factor is associate to \(P\) since \(j\) is invertible
modulo \(2D\). Writing \(G=a/P^h\) with \(a\in A\) and
\(h\ge0\) minimal, \(a\overline a=P^h\overline P^h\) forces
\(h=0\). Write \(G=\sum_{j=0}^{D-1}a_j\zeta^j\) with
\(a_j\in\mathbf Z\). The constant coefficient of \(G\overline G\)
in this basis is \(\sum_j a_j^2=1\), so \(G=\pm\zeta^j\)
for some \(j\). In \(A[1/2]/3A[1/2]\) the order of \(\zeta\)
is still \(2D\), since \(\zeta^D=-1\ne1\).
The congruence therefore gives \(G_C=G_k^N\).
The prefactor involving the two resultants also raises to the \(N\)-th power. This proves exact descent of the signed compact constant, uniformly in the number of cells.

\proofstep{2}{Descent of the arithmetic constant}\hypertarget{proofstep:7231433}{}  First suppose the coset sum is in the finite range, or suppose the common-group character \(\Theta\) is wild. Put \(Y=R\otimes T\). Its wild inertia invariants vanish. By Step~(1), wild invariants in \(Y\) would imply \(T\simeq R^\vee\chi\) for a tame character \(\chi\), by the action on the one-dimensional intertwiner space. The rank-two correspondence preserves these twists. The compact formulas just proved give a monomial under every tame twist in the two cases under consideration, whereas the compact untwisted self-pair has a nontrivial Euler factor. In the common-group case with wild \(\Theta\), Tate's formula gives the same exclusion directly.

For a representation with no tame constituent, the tame twisting formula applies to \(\Ind_{C/k}1-N\), a tame virtual representation of rank zero and determinant one. The odd abelian induction constant is one, by pairing each nontrivial character with its inverse. Thus \(w_C(Y|_{W_C})=w_k(Y)^N\). In the wild common-group case the compact Tate expression also raises to the \(N\)-th power, by the identical rank-one argument on \(E_C/E\) and transitivity of the trace. For both ranges the ratio of the compact and arithmetic centred constants is consequently an \(N\)-th root of unity. The conductor equality follows from the equal upstairs exponent and tame scaling of the Swan conductor, or from the tame unramified twist calculation that follows. See \cite[\S4.6]{DeligneHenniart}.

To remove this root without restricting either central character, first match the response to every tame twist. In the finite range the compact change is \(\chi(D)^{-1}\), where \(D=N_{E_X/k}N_{E_Z/k}(x+y)\). Both \(u\) and \(s(u)\) are principal units. The same \(D\) embeds in \(C\). In the common-group wild range the response is the norm to \(k\) of the Tate twisting class of \(\Theta\) with the additive character in the Tate formula, using the same inverse convention. It too embeds under tame extension, by the local restriction law. Over \(C\) all tame twists of the dihedral pair agree, so these compact classes equal the arithmetic twisting class there. Its restriction law and \(k^\times\cap U_C^1=U_k^1\) identify the classes over \(k\). Now twist the two inputs individually so their determinants are \(2\)-primary, including at a uniformizer. This is possible because squaring is bijective on the odd-order residue characters. The computed quotient is unchanged. See \cite[(4.21.2)--(4.21.3)]{DeligneHenniart}.

In this normalization all compact character values lie in \(\mathbf Q(\mu_{2^\infty})\). A unit of odd order in a ramified quadratic field comes from the base, and the square of a field uniformizer is a base uniformizer times a unit. Both normalized Weil representations are irreducible on wild inertia. By the determinant calculation in \S\ref{sec:inputs}, they have finite image and characters in this field. Their tensor has the same two properties, so its arithmetic root belongs to the field by the finite-quotient argument there. Thus the quotient belongs to \(\mathbf Q(\mu_{2^\infty})\), which contains no nontrivial cube root of unity. This proves the signed comparison in both wild ranges.

Finally suppose \(\Theta\) is tame, including unramified. It equals \(\chi\circ N_{E/k}\) for a tame \(\chi\), since the residue norm on the common residue field is squaring and a norm uniformizer has valuation one. Consequently the two compact representations differ by duality and this twist. The arithmetic tensor is \((1\oplus A)\chi\), where \(A=\Ad^0R\) has no wild inertia invariants and has determinant one. At \(\chi=1\) its root \(w(A)\) is a sign by duality. Over \(C\) the dihedral comparison and the compact Tate formula give the sign \(\omega_{\pi_x,C}(-1)=\omega_{\pi_x}(-1)^N\). Tame restriction gives \(w_C(A_C)=w_k(A)^N\) as above. Oddness of \(N\) settles the sign over \(k\).

For tame \(\chi\) compare the adjoint twisting class. With residue additive character \(z\mapsto(-1)^{\Tr(b z)}\), the compact self-pair formula after removing \(w_k(\chi)\) has twist multiplier \(\chi([b]N_{E/k}(x)^{-1})\). Indeed in the Tate formula \(x\) has valuation one less than the additive conductor ideal and the induced residue additive character at \(x\) is the displayed one. On residue units the character is \(\bar\chi^2\); changing variables by squaring gives the extra factor \(\bar\chi(b)\) relative to \(w_k(\chi)\). Unramified characters give the valuation \(-v_E(x)=m\) in the multiplier. Under odd tame extension \(b\) stays the same element of the extended residue field, because the residue trace pairing is \(e(C/k)\Tr_{k_C/k}\) and its ramification factor is odd. The norm of the unchanged \(x\) also embeds unchanged. Over the dihedral field the compact multiplier equals the arithmetic one for every tame test, so (4.21.3) identifies it over \(k\). This gives the conductor, phase and Euler factor for the tame common-group case, and completes the equal-rank calculation. The same compact multiplier follows from the balanced basis \((1,x)\) in the published equal-rank formula. See \cite[Definition~6.1 and Corollary~7.12]{PaSt08}.
\end{proof}

\begin{proposition}[The squared quadratic comparison over a dyadic field]\label{calcs:A2.5}
Let \(F\) have characteristic zero and residue characteristic two.
For two twist-minimal ramified quadratic inputs of the same odd Swan,
outside the tame dual orbit, the compact and arithmetic pair exponents
and the squares of their centred constants agree over \(F\).
\end{proposition}
\begin{proof}
Let \(K/F\) be unramified quadratic with residue extension \(k_2/k\).
Write \(w_N,w_A\) for the compact and arithmetic constants and \(b\)
for the compact exponent at additive conductor \(\pp_F\).
We prove
\[
 w_{N,K}=(-1)^b w_N^2 .
\]
The compact exponent is unchanged over \(K\). In fact the companion
distance is unchanged, and in the common-group formula the two
unramified signs of Proposition~\ref{prop:tamelabel} cancel, leaving
\(\Theta\circ N_{EK/E}\) with unchanged conductor. The common signed
generator can be used before and after extension. Since the pair is
outside the tame dual orbit, the tensor \(Y\) has no wild invariants
by the intertwiner argument in Proposition~\ref{calcs:A2.4}.
Consequently the arithmetic exponent is \(\Sw Y\), unchanged over
\(K\), and \(w_{A,K}=(-1)^{\Sw Y}w_A^2\) by induction and the
unramified quadratic twist law. The induction constant is raised to
the fourth power. Proposition~\ref{calcs:A2.4} over \(K\) now gives
both \(b=\Sw Y\) and the claimed square identity as soon as the
compact formula is proved.

For a common group the Tate additive character in
Lemma~\ref{calcs:A2.3} has even conductor exponent \(2-2a\).
The unramified induction constant over \(E\) is therefore one, and
the unramified twist contributes
\((-1)^{a_E(\Theta)}=(-1)^b\). The central sign squares as required.

In the finite range the two resultant arguments in
Lemma~\ref{calcs:A2.2} both have field valuation \(d-4a\), so
the extra signs of their labels cancel. The additive prefactor
squares. It remains to prove
\[
 G_K=(-1)^nG_F^2,\qquad n=d-2\equiv 4a-d\pmod 2 .
\]
This is immediate for the single cell \(d=2\). For \(d\ge3\)
we use the elementary polarization and stationary evaluation
\eqref{eq:calculation-326}--\eqref{eq:calculation-329} proved
below directly from the summand of Lemma~\ref{calcs:A2.2}.
A stationary \(u_*\) remains stationary, and \(P_K(u_*)=P_F(u_*)^2\).
This proves the formula for even \(n\).

For odd \(n\) put \(\epsilon(v)=(-1)^{\Tr_{k/\mathbf F_2}v}\)
and write \(\epsilon(Cvw)\) for the polar pairing on the middle
grade \(k_0\). With compatible digit coordinates, the two middle
functions satisfy
\[
 p_K(x)=p_F(\Tr_{k_2/k}x)\,\epsilon(C N_{k_2/k}x).
\]
Indeed, lift \(x\) to \(t\) in grade \(k_0\) and write \(\sigma\)
for the unramified involution. Compare the two increments \(t,\sigma t\)
at \(u_*\) with the single ground increment
\(z=(1+t)(1+\sigma t)-1\), whose digit is \(\Tr_{k_2/k}x\).
The first field character uses the exact norm. In the second,
the product error of \(s_{u_*}\) has grade at least
\(2k_0+d-2=2a-1\), where the ordinary character is trivial by the
dyadic ramified trace. The additive discrepancy is the negative
of the mixed difference in \eqref{eq:calculation-327} at
\(t,\sigma t\). It belongs to the ground field by symmetry.
Its last digit is \(C x\sigma x\) in the polar pairing, by the
same bilinear calculation over \(k_2\) before applying any residue
trace. This gives the stated sign.

Choose \(\alpha\in k_2\) of trace one and norm \(A\).
Then \(\epsilon(A)=-1\) because \(X^2+X+A\) is irreducible.
Writing \(x=v+\alpha y\), the normalized middle sum is
\[
 g_K=q^{-1}\sum_{v,y\in k}p_F(y)\,
          \epsilon\bigl(C(v^2+vy+Ay^2)\bigr)
     =-p_F(C^{-1/2})=-g_F^2.
\]
Indeed summation in \(v\) imposes \(Cy=C^{1/2}\), and the last
equality is \eqref{eq:calculation-328}. This proves the compact
formula, including the sign at odd \(n\).
\end{proof}

\begin{proposition}[Squared factors at unequal depths and scalar twists]\label{calcs:A2.6}
Keep \(F/\mathbf Q_2\), the level-one \(\psi_F\), and the source \(\tau_0,T_0\) of odd Swan \(m=2a-1\). We prove the remaining squared comparison
\(w_F(\tau_0\times B)^2=w_F(T_0\otimes T_B)^2\), with the same conductor, for \(B\) outside the tame dual orbit. Here \(B\) ranges over all quadratic supercuspidals. There are two sorts of twist-minimal quadratic simple types in this calculation. A ramified quadratic defining field has half-integral depth. An unramified quadratic defining field gives an unramified quadratic induction and includes the residual cuspidal type at depth zero. Scalar twists are allowed on either input.
\end{proposition}
\begin{proof}
\proofstep{1}{Both minimal fields ramified}\hypertarget{proofstep:7246154}{} Suppose that both minimal inducing fields are ramified.  For unequal half-integral depths \(t>u\), let \(x,y\) be the respective coefficients in \(D_x,D_y\), and \(\Lambda_x,\Lambda_y\) the true compact characters. The earlier equal-rank companion calculation gives
\begin{equation*}
\fitmath{.987\linewidth}{w_F(\tau_x\times\tau_y)=
\frac{\psi_F(2\Tr x+2\Tr y)}
     {\Lambda_x(N_{D_y/F}(x+y))\,\Lambda_y(N_{D_x/F}(x+y))}.}
\end{equation*}
A scalar twist of integer depth \(h<t\) may be put on the higher input by determinant covariance. Adding its coefficient to \(x\) preserves its odd valuation. The support computation uses \(v(p_Z-p_X)\ge1,\ v(n_Z-n_X)=1\) in the scale \(\varpi^{t+1/2}\), so the two cells have matched resultant of valuation two. If the minimal depths coincide and the scalar depth is smaller, redistribution produces two odd minimal types of the same depth and the finite-sum or the common-group argument above applies.

If the common scalar depth \(h\) exceeds both minimal depths, write \(Q=\tau_{x_0}\chi\), \(x=x_0+c_\chi\), and take \(y\) for the unchanged lower input. Then
\begin{equation*}
\fitmath{.987\linewidth}{\frac{w_F(Q\times\tau_y)}{w_F(Q)^2}
=\frac{\psi_F(2\Tr y)}
 {\Lambda_Q\bigl(N_{D_y/F}(x+y)/x^2\bigr)\,
    \Lambda_y\bigl(N_{D_x/F}(x+y)\bigr)}.}
\end{equation*}
Here \(\Lambda_Q=\Lambda_{x_0}(\chi\circ N_{D_x/F})\). We use the integral-scale calculation with high companion \(A\) for \(\varpi^h x\), opposite companion \(G\) for \(-\varpi^h y\), and nilpotent reference \(G_*\). The residual trace of the high scalar vanishes in characteristic two. Thus \(p_G-p_A\in\pp_F\) and \(n_G-n_A\) is a unit. The determinant twist transports the genuine high test by the scalar shear and diagonal change of basis. In the comparison of \(G\) with \(G_*\) the rows multiplying \((k+k^{-1}-2I)e_1\) agree in the residue field. This retains the full middle contribution also at even \(h\). Removing the nilpotent integral leaves the displayed ratio. This argument includes equal minimal depths with a higher scalar twist.

Take \(K/F\) unramified quadratic. At an embedded field element \(z\) the strictly local lift on an odd quadratic type has value \((-1)^{v_Dz}\Lambda(z)^2\), also after a scalar twist. In the first formula both endpoints have valuation \(-4t=-2(2t)\) in their own ramified quadratic field. In the relative formula the first is a principal unit and the second has valuation \(-4h\). The additive phases square. For the high scalar type \(w_K(Q_K)=w_F(Q)^2\) by the standard local rank-two scalar comparison, induction of local constants, and even Swan \(2h\). Thus the compact pair constant over \(K\) equals the square over \(F\). The arithmetic tensor has a unique positive break \(v=t\) or \(h\), since the two actual breaks differ. Its Swan \(4v\) is even, and unramified quadratic induction gives the identical square law. On \(K\), the two minimal cores become dihedral after the compositum of their special imprimitivizing cubics. For each core take its own cubic first if needed. Since \(q_K\equiv1\pmod3\), the cubics are cyclic, and further cubic restriction preserves imprimitivity and irreducibility on wild inertia. Thus \cite[\S\S46.5, 51.2]{BHGL2} applies successively. The local odd norm formula for the two endpoint characters and the trace formula for the additive phases raise the compact constant to the degree of the compositum, also for the relative formula after the standard scalar comparison. \cite{DeligneHenniart} gives the same power for the arithmetic tensor, with determinant-one tame permutation correction. The dihedral comparison identifies the powers. For clarity, the possible residual odd root over \(K\) also disappears without assuming general lifting: modulo \(2\)-power roots of unity the arithmetic quotient \(w(Q\otimes T_y)/w(Q)^2\) equals the character \(\det T_y\) evaluated at the standard twisting class of \(Q\), by the unequal-break formula. That class is \(N_{D_x/F}(x)^{-1}\) with the multiplier convention here, after extension of scalars to \(K\). The first relative endpoint and \(N_{D_x/F}(x+y)/N_{D_x/F}(x)\) are principal units; the compact quotient has the same tame value. For two unequal half-integral types one obtains the same relative comparison by dividing their displayed formula by the square of the higher standard constant. Consequently the quotient over \(K\) is both \(2\)-primary and of order dividing a power of three. This proves the squared comparison over \(F\). Both conductors are \(4+4v\) and both Euler factors are one. See \cite[Theorems~4.2 and~4.6]{DeligneHenniart} and \cite[\S\S46.5, 51.2]{BHGL2}.

\proofstep{2}{Unramified quadratic inducing field, including depth zero}\hypertarget{proofstep:7250576}{} Suppose instead that the quadratic inducing field \(K/F\) is unramified.  Let \(B\) have Weil parameter \(\Ind_{W_K}^{W_F}\xi\), with \(\xi\) regular of actual integral depth \(h\); \(h=0\) includes regular residue characters. Set \(D=EK\), \(\beta=H\), and take an ordinary coefficient \(c\in K\) for \(\xi\). At depth zero take any integral cyclic lift of a residue generator. Write \(x=\beta+c,\ U=N_{D/E}(x),\ V_1=N_{D/K}(x)\), and \(\lambda=\Lambda_{\tau_0}\). In this case there is even a signed ground-field comparison:
\begin{equation*}
\fitmath{.987\linewidth}{\begin{aligned}
h<a:\quad w_F(\tau_0\times B)
 &=-\frac{\psi_F(2\Tr_{E/F}\beta+
                         2\Tr_{K/F}c)}
          {\lambda(U)\xi(V_1)},&
 a_F&=4+2m,\\
h\ge a:\quad \frac{w_F(\tau_0\times B)}{w_F(B)^2}
 &=\frac{\psi_F(2\Tr_{E/F}\beta)}
          {\lambda(U)\xi(V_1/c^2)},&
 a_F&=4+4h .
\end{aligned}}
\end{equation*}
The two Euler factors are one. The formulas allow arbitrary scalar twists on \(B\); a scalar twist on \(\tau_0\) may instead be placed on \(B\).

On the arithmetic side use induction of local constants, first over \(K/F\), then the standard scalar formula for the locally characterized quadratic restriction \((T_0)_K\). Its genuine field character on \(D^\times\) is \(\lambda_K(z)=(-1)^{v_Dz}\lambda(N_{D/E}z)\). In the lower range the one-coset standard formula over \(K\) has denominator \(\lambda_K(x)\xi(V_1)\); \(v_Dx=-m\) is odd. In the upper range divide by \(w_K(\xi)^2\) and apply the relative scalar formula from the integral-depth calculation, with denominator \(\lambda_K(x)\xi(V_1/c^2)\). Here \(v_Dx=-2h\) is even. The square of the quadratic unramified induction constant is one, and \(\psi_K=\psi_F\circ\Tr_{K/F}\) gives the two displayed numerators. The pure higher break gives the stated conductors.

For the compact calculation in the lower range write \(X=\varpi^a\beta,\ Z=-\varpi^ac\), and \(p_T=-\Tr T,\ n_T=NT\). The companions \(G_X,G_Z\) in the respective bases \((1,X),(1,Z)\) obey \(L=p_Z-p_X\in\pp_F\) and \(v_F(M)=1\) for \(M=n_Z-n_X\). Set \(R=M+LG_X,\ C=M+LG_Z,\ \rho=(L,M-Lp_X)\). As before \(R n(-L)=C\) and \(G_X-n(-L)G_Zn(L)=e_1\rho\). The direct and dual supports in the usual row test are \(N J_a,\ N J_a R^{-1}\), \(J_a=1+\frP_2^a\). In fact its Fourier box is \(Re_1+\pp_E^{a+2}\). For the lower vector take \(Z=\varpi^{a-h}Z_0\) with \((1,Z_0)\) an integral basis at a regular leading coefficient. In its true basis the diagonal and lower exponents of the ordinary group are at least \(\lceil a/2\rceil\) and \(\lfloor a/2\rfloor+a-h\), respectively. Both reach \(\lfloor h/2\rfloor+1\). Gauss decomposition supplies the upper character, with the error in its denominator of valuation at least \(a+1\). When a lower scalar twist dominates its minimal unramified type, transfer that twist to \(\beta\) first, then recombine the two characters using norm transitivity. The shifted \(\beta\) remains odd-minimal. The phase error \(\rho(k+k^{-1}-2I)e_1\) vanishes; the remaining phase is \(2L\) at the scaled character. The second endpoint is in \(F^\times U_K^1\) and \(v_K(V_1)=-m\). The central and principal-unit action there is \((-1)^{v_K(V_1)}\xi(V_1)=-\xi(V_1)\), also at depth zero. The functional-equation central character accounts for the minus sign in \(C=-\varpi^{2a}V_1\); \(R=\varpi^{2a}U\). This gives the first identity.

For the upper range let \(X=\varpi^hc,\ Z=-\varpi^h\beta\), \(f(T)=T^2+uT+v,\ g(T)=T^2+pT+n\) their polynomials, \(A,G\) their companions, and \(G_*=E_{21}\) the opposite nilpotent reference. Thus \(p,n\in\pp_F,\ v\in\OO_F^\times\); \(u\) may be a unit. Set \(L=p-u,\ M=n-v,\ R=g(A),\ C=-f(G)\), \(\rho=(L,M-Lu)\), giving the same two companion identities. Both \(R,R_*=A^2\) are integral units and \(t_0=R/R_*=g(X)/X^2=V_1/c^2\) lies in \(1+\pp_F\OO_F[X]\). Write \(\ell=\lceil h/2\rceil,\ b=\lfloor h/2\rfloor+1,\ K_i=1+\pp_F^iM_2(\OO_F)\), and \(\phi_h(z)=\psi_F(\varpi^{-h}z)\).

A true high Whittaker vector can be chosen ordinary on \(K_b\) for \(\phi_h(\tr A(k-1))\), with prescribed right Whittaker character on \(n(\pp_F^\ell)\) and right \(t_0\)-eigenvalue \(\xi(t_0)\). For a scalar-dominant twist write \(X=x_0+\varpi^{h-h_0}X_0\) with \(x_0\) scalar and \(X_0\) regular in the minimal twist. Transport its vector by the corresponding diagonal basis change and upper shear. At each \(k\in K_b\) the weighted lower term is in the true ordinary subgroup, the upper root provides the upper entry of the phase, and the determinant twist supplies the scalar trace; the product errors have valuation at least \(2b\ge h+1\). The raw vector has the prescribed values on \(K_b\) at the identity. Project first on this character and then on the specified upper-root character; both projections retain its value at one. The root subgroup normalizes the first isotype because \(b+\ell\ge h+1\). The element \(t_0\) already acts on the raw vector by its genuine principal-unit character. It commutes with \(A\), and its commutator with \(n(z),\ z\in\pp_F^\ell\), is ordinary with zero trace phase, by \(\tr A(t_0E_{12}t_0^{-1}-E_{12})=0\) and the error bound \(2\ell+1\ge h+1\). Thus both projections preserve that eigenvalue. This argument also works for a scalar twist of a depth-zero type.

We use the row test at \(e_2^t+\pp_F^b\OO_F^2\) with phase \(\phi_h(-Mw_1-Lw_2)\) on increments. For \(w=e_2^tg\), \(D_0=\det g\), conjugating \(n(D_0 z)\) by \(g\) gives \(1+z(w_2,-w_1)^t w\). Comparing the left and right characters for \(z\in\pp_F^b\) forces \(D_0\equiv wA(w_2,-w_1)^t\equiv1\bmod\pp_F^\ell\). Modulo the upper subgroup the direct integral lies in \(K_\ell\); the right upper-root character enforces the remaining first diagonal congruence modulo \(\pp_F^b\), giving the common nonzero direct volume. In the dual, \(y=g^{-1}e_1\equiv Re_1\bmod\pp_F^\ell\) gives \(D_0^{-1}\equiv(-y_2,y_1)Ay\equiv\det R\bmod\pp_F^\ell\). The last equality uses \(RA=AR\) and \(Ae_1=e_2\). Thus the dual variable is \(kR^{-1}\), \(k\in K_\ell\), with the same measure as for \(R_*\). The congruences use solely the genuine projected vector, even when \(\OO_F[X]\) is a nonmaximal order.

On \(K_\ell\) the transported lower ramified vector has phase \(\phi_h(-k_{12}/k_{22}+nk_{21}+p(k_{22}-1))\), by the upper/diagonal/lower decomposition in \((1,Z)\). Put \(k'=n(L)kn(-L)\), \(\delta_L=k'_{12}(k'_{22}-1)\). After removing the field scalars and the common high vector the full dual exponent modulo \(\pp_F^{h+1}\) is
\(2L-\tr(A(k-1))+\delta_L+\rho(k+k^{-1}-2I)e_1\).
For the nilpotent reference use \(p=n=0\). Since \(L-L_*=p\) and \(\rho-\rho_*\in(\pp_F)^{\oplus2}\), the last two terms change by elements of \(\pp_F^{2\ell+1}\). In particular the middle-layer contribution at even \(h\) is retained in both integrals and cancels. The phase left in the ratio is \(\psi_F(2\Tr_{E/F}\beta)\). The endpoint \(C=-\varpi^{2h}U\) contributes its true ramified field character, and \(t_0\) contributes \(\xi(V_1/c^2)\). The central sign cancels the minus in \(C\) and restoring \(\psi_F\) removes the central powers of \(\varpi\). The nilpotent reference has constant \(w_F(B)^2\) by local multiplicativity. This proves the second signed identity.

\proofstep{3}{Quadratic comparisons at integral depth}\hypertarget{proofstep:7258100}{} For integral test depth, the following comparison applies to both preceding cases.  The high vector required here is exactly the rank-two projected vector of the integral-depth chart in the proof of Lemma~\ref{calcs:D1.1}, with the sign of the additive character reversed if needed. For a scalar-dominant translate of a ramified core of Swan \(2a_0-1\) use \(h_0=a_0\) in its triangular basis change. Then \(b\ge\lceil a_0/2\rceil,\ b+h-a_0\ge\lfloor a_0/2\rfloor\), which are the actual diagonal and lower thresholds. Its principal eigenvalue at \(R/R_*\) survives the two projections as proved there. No eigenvalue at \(R\) alone is required. On the low ramified vector with \(a\le h\), \(\ell\ge\lceil a/2\rceil\) and \(\ell+h-a\ge\lfloor a/2\rfloor\) give the asserted lower triangular action including \(h=a\). The nilpotent reference needs only the first congruence in physical coordinates. In particular \(-f(G_*)\) there is lower triangular with unit diagonal entries \(-v\) and physical off-diagonal entry divisible by \(\varpi^h\), so it acts trivially on the spherical reference.

For \(k'=n(L)kn(-L)\) the conjugation identity gives
\(-\tr(G(k'-I))=-\tr(A(k-I))+\rho(k-I)e_1\).
The left upper factor contributes \(L\) and the Fourier row contributes \(\rho k^{-1}e_1\) in the exponent. Their sum with the last term above is \(2L+\rho(k+k^{-1}-2I)e_1\), retaining the upper denominator correction \(\delta_L\) separately. This checks the sign and both occurrences of \(L\) before reduction. At even \(h\), \(k-I\) has grade \(\ell\), the quadratic errors are of grade \(2\ell=h\), and only the difference gains the extra digit since \(L-L_*,\rho-\rho_*\) vanish modulo \(\varpi\). This proves the comparison also for a scalar-dominant ramified high core. In the complementary comparison with an unramified inducing field at \(h<a\), a scalar transferred between the two field labels cancels on the common resultant by transitivity of norms. The additive trace of the sum is unchanged.
\end{proof}

\begin{lemma}[Odd descent of ramified quadratic pair factors]\label{calcs:A2.7}
Assume the compact equal-rank integral formulas, the signed dihedral pair comparison, and the local rank-two standard correspondence. The cubic label transport and signed power laws below descend the individual ramified quadratic pair factors along an odd tower making both inputs dihedral. Conductors and Euler factors descend before the signs; no squared pair theorem is required as an additional input.
\end{lemma}
\begin{proof}
\proofstep{1}{Cubic reduction to dihedral parameters}\hypertarget{proofstep:7260803}{}  The squared pair theorem can be omitted from these four arguments. We give the order of deduction to avoid using any equality of signs to establish its own conductor or lift. Assume the compact equal-rank integrals quoted there, the signed dihedral theorem and the rank-two standard construction. We use the actual cubic label proof in the proof of Proposition~\ref{calcs:A1.1}, including its last paragraph. If one of two wild-irreducible quadratic cores is primitive, choose its imprimitivizing cubic by the action on the three projective involutions. If the other is still primitive after restriction, repeat over the new field. A dihedral irreducible remains dihedral by disjointness of the odd extension from its quadratic inducing field and the half-integral slope of its core. If a cubic step is nonnormal while the other input is still primitive over that cubic, its projective wild group is \(V_4\) and the action on the involutions must remain transitive. For \(q\equiv-1\bmod3\), the only way a primitive input can remain primitive over the nonnormal ramified cubic is for the action to factor through the unramified cubic. Indeed nontrivial tame action is a three-cycle, and the ramified cubic kills it, leaving a Frobenius transposition. Thus take the unramified cubic first whenever needed. Equivalently for \(q\equiv1\bmod3\) every step is cyclic, and for \(q\equiv-1\bmod3\) take first the unramified cubic if required and then the unique ramified cubic up to conjugacy if required. In the latter step both restricted cores are imprimitive. These are exactly the hypotheses of the cubic label proof.

In particular apply Proposition~\ref{prop:tamelabel} to each
odd core separately. For a step \(J/F\) and either type
field \(E\), write \(\zeta=\det\Ind_{J/F}1\). Then
\[
 \Lambda_J(u)=\Lambda(N_{EJ/E}u)\quad(u\in U_{EJ}^1),
 \qquad
 \Lambda_J(z)=\zeta(\varpi_F)^{v_Ez}\Lambda(z)^3
       \quad(z\in E^\times).
\]
Indeed \(N_{EJ/E}z=z^3\) and \(e(EJ/E)\) is odd.
For the first identity over a nonnormal cubic the last
step of that proposition is essential. After the unramified
quadratic extension the cubic is cyclic, and the norm
back to \(EJ\) is onto on principal units by residue trace
on each grade. This argument compares the two routes for
a single coefficient and uses no pair factor. In particular
\eqref{calc:287a} alone would not specify the sign on an odd
valuation. On a common field the two signs cancel, so the
product label is the full norm pullback.

\proofstep{2}{Wild invariants and conductor exponents}\hypertarget{proofstep:7262451}{}  Outside the tame dual orbit the tensor has no wild invariants. For two odd cores a nonzero wild intertwiner would give a tame twist of the dual by Schur's lemma. Minimal different depths or a dominating scalar already exclude this by the breaks. At equal odd Swan \(2a-1\), a tame dual twist implies \(d\ge a+2\). Here is a direct verification for the two normalized
uniformizers \(X,Z\) with the sign convention of
Lemma~\ref{calcs:A2.2}. A tame determinant twist is trivial on
\(1+\frP^a\). By compact induction a tame duality gives an
intertwiner on the intersection of the two conjugated ordinary
groups. On multiplying the trace coefficients by \(\varpi^a\)
their cosets \(G_X+\frP^{a+1}\) and the conjugate of
\(G_Z+\frP^{a+1}\) meet. Indeed the annihilator of a lattice
intersection is the sum of the annihilators, and
\((\frP^a)^\perp=\frP^{1-a}\).

Each matrix in the intersection shifts both chains onto
themselves by one step. Its square divided by \(\varpi\)
is a chain unit and its trace is in \(\pp_F\), so its
polynomial is Eisenstein. Both chains consist of fractional
ideals for the field it generates, as its integer ring is
generated by the matrix. They therefore agree up to index
shift. Taking traces and determinants in the common chain gives
\begin{equation*}
\fitmath{.987\linewidth}{v_F(n_Z-n_X)\ge1+\lceil a/2\rceil,\qquad
 v_F(p_Z-p_X)\ge a-\lfloor(a-1)/2\rfloor .}
\end{equation*}
Indeed the trace error has grade at least \(a+1\) before
rounding to ground valuation, and each determinant error has
total grade at least \(a+2\). Hence \(v_{E_X}(M+lX)\ge a+2\).

In the resulting common presentation, every self-intertwiner
of the ordinary character lies in \(E_X^\times(1+\frP^a)\).
By the same chain argument, remove a power of \(G_X\) to
obtain a chain unit \(g\) with
\([g,G_X]\in\frP^{a+1}\). Let \(z\) be its value on \(1\)
in \(E_X\). Then \(z\) is a unit, and \(g-M_z\) kills \(1\)
and sends \(X\) into \(\pp_{E_X}^{a+1}\). The two weights
give \(g-M_z\in\frP^a\). Since the extended types are
characters, the tame duality now identifies them on the
common group, so \(\Theta\) is tame. Conversely a tame
\(\Theta\) is a tame norm pullback by residue squaring
and the valuation of a uniformizer norm. Conversely a tame dual relation after restriction would already give a wild intertwiner before restriction, since wild inertia is unchanged. Thus both Euler factors are one throughout the other cases, by the rank-two standard twist bijection and the supercuspidal Euler criterion.

The compact exponents for conductor ideal \(\pp\) in these wild cases are \(4\max(t,u,h)\), \(4a-d\) for \(2\le d\le a+1\), and \(2a-2+a_E(\Theta)\) in the common group with wild \(\Theta\). They scale by the ramification index. For a ramified cubic this follows from \(a_J=3a-1,\ d_J=3d-4\) in the finite case, and from \(a_{EJ}(\Theta_J)=3(a_E(\Theta)-1)+1\) in the common case, where the two label signs cancel. One has \(d_J\le a_J+1\) even at \(d=a+1\). A common group stays common by using the actual opposite coefficients. The arithmetic Swan scales by the same index. Equality of exponents follows from the signed dihedral theorem at the top. For the tame dual orbit use the separate calculation of Lemma~\ref{calc:303d}.

\proofstep{3}{Restoring arbitrary tame twists}\hypertarget{proofstep:7264367}{}  At a cubic step let \(\eta\) be any tame character of \(J^\times\), and \(\eta_0=\eta|_{F^\times}\). For any wild tensor \(V\) above, the ratio for twisting \(V_J\) by \(\eta\) equals the ratio for twisting \(V\) by \(\eta_0\). This follows from induction and \cite[4.6]{DeligneHenniart} applied to \(\Ind\eta-\Ind1-(\eta_0-1)\), of dimension zero and determinant one. The identical restriction rule holds for the compact ratios.

\noindent\(\bullet\)\enspace In the resultant formulas twist the second field label (the lower input if the scalar dominates). Its argument is the embedded resultant, and its field norm is unchanged as a ground element. All principal sums, ordinary coefficients and the reference \(w(Q)^2\) are unchanged.

\noindent\(\bullet\)\enspace For wild \(\Theta\) apply the same arithmetic ratio rule in dimension one to \(EJ/E\) with \(\psi_x\). The twist \(\eta\circ N_{EJ/J}\) restricts to \(\eta_0\circ N_{E/F}\). The central factor at \(-1\) is unchanged.

\noindent\(\bullet\)\enspace In Lemma~\ref{calcs:A2.10} divide out \(w(\chi)\) first and use the rule on \(A\). The compact argument \([b]N_{E/F}(x)^{-1}\) embeds unchanged, by the residue trace and odd ramification. Thus this case also needs no restriction on \(q\bmod3\).

Every ground tame character extends to \(J^\times\) as a tame character. This follows by character extension from \(F^\times/U_F^1\) in \(J^\times/U_J^1\). Equality of ratios therefore descends from the dihedral comparison all the way to the ground, even if \(3\mid q-1\).

\proofstep{4}{Two-primary normalization of the absolute root}\hypertarget{proofstep:7265994}{}  By these ratios and unramified shifts one may first normalize each of the two individual determinants to be trivial on Teichm\"uller units and on the uniformizer. Residue squaring is bijective. In the wild cases the compact root belongs to \(\mathcal B=\mathbf Q(\mu_{2^\infty})\). Indeed for either field label the square of the value at any field element is the value at a ground scalar times a principal-unit value, by total ramification and the common residue field. The normalized centre is two-primary, as are the additive phases. All the finite sums and their normalizations, the wild Tate factor in Proposition~\ref{calcs:A2.9}, and the standard reference in the scalar-dominating formula consequently lie in \(\mathcal B\). Indeed each normalized quadratic is irreducible on wild inertia, also after a scalar twist. The argument in \S\ref{sec:inputs} gives finite image and character values in \(\mathcal B\) for both parameters, hence also for their tensor. The same finite-quotient argument puts the arithmetic root and each normalized standard root in \(\mathcal B\). By the signed power laws below the discrepancy has order dividing a power of three. It lies in \(\mathcal B\), which has no primitive cube root of unity, proving equality. In Lemma~\ref{calcs:A2.10} use self-duality at \(\chi=1\) in place of this field argument. This ends the descent subject to the indicated input integrals and the power laws below.
\end{proof}

\begin{proposition}[Signed quadratic factors at unequal depths]\label{calcs:A2.8}\label{calc:303b}
Let \(F/\mathbf Q_2\). For two irreducible rank-two parameters, write the scalar-minimal cores as \(R_0,T_0\), and put the product of the removed scalar characters on either input. Write \(t,u\) for the minimal depths and \(h\) for the scalar height, zero at tame or unramified height. The full signed pair comparison holds if \(t\ne u\) or \(h>\max(t,u)\). In particular it holds when the two actual depths differ: any common scalar redistribution preserves the tensor product and the compact pair. The signed conclusion includes pairs with one or both cores primitive. It also holds at equal half-integral depth when the finite-sum calculation for the two ramified types has \(d=2\), i.e. the distinct leading normalized-square case.
\end{proposition}
\begin{proof}
We use only the local rank-two standard comparison, the two compact formulas in the proof of Proposition~\ref{calcs:A2.6}, the local dihedral pair computation, and the common descent immediately above.

For clarity, in the outer range let \(f=2+2u,\ k=2+2t\) for the low and high actual inputs. If \(t>2u\) and \(k-f\ge\max(1,a(\delta\omega))\) for their centres \(\delta,\omega\), then Lemma~\ref{calc:255ak} proves the compact identity with the two standard factors of the high input and its twist by \(\delta\). \cite[4.6]{DeligneHenniart} gives the same arithmetic product by subtracting \(1+\delta\) from the lower input. This already gives a direct proof there. The following odd-degree argument removes the depth gap conditions.

If either core is induced from the unramified quadratic extension, including the depth-zero case, the signed unramified-inducing comparison applies after redistributing scalars. Both dihedral cores are covered by the dihedral formula. It remains to consider ramified compact cores at half-integral depths. Assume first \(t>u,\ h<t\), and put the scalar on the higher core. It is again an odd quadratic type, of the same odd Swan. The other case is \(h>\max(t,u)\); put the scalar on a core of maximal depth, and write \(Q\) for this higher input. These cases exhaust unequal minimal depths and scalar domination for half-integral cores. For equal minimal depths and \(h<t\) redistribute the scalar before checking \(d=2\).

Take a tower of odd cubic steps making both cores dihedral. For \(q\equiv1\bmod 3\) take the cyclic steps of the common descent above, proving the pair comparison by the same power laws as below. There is no prior pair comparison needed for a primitive input. When \(q\equiv-1\bmod3\) take an unramified cubic first if needed, then a totally ramified tame cubic if needed. This suffices by the imprimitivizing cubic argument of the squared theorem: all ramified tame cubic fields are conjugate when cubing is bijective on residue units, as is still the case after an odd residue extension. A chosen conjugate is enough for a Weil representation, and a dihedral input remains dihedral under odd restriction.

Here are the two power laws at each step \(J/F\), with the current field relabeled \(F\) and the trace additive character above it. The additive conductor ideal is the first prime in both fields. In the nonnormal case \(\Ind_{J/F}1\) has determinant the unramified quadratic character, since the sign of the tame three-cycle is one. In the cyclic case its determinant is trivial. Denote this determinant by \(\zeta\). The induction constant satisfies \(\lambda(J/F)^2=\zeta(-1)=1\). For a Weil representation \(V\) without wild inertia invariants, induction and the tame twisting formula for \((\Ind1-3)\otimes V\) give
\begin{equation*}
\fitmath{.987\linewidth}{w_J(V_J)\lambda(J/F)^{\dim V}
     =w_F(V)^3\,\zeta(c_V),}
\end{equation*}
where \(c_V\) is its local twisting class. For unramified quadratic \(\zeta\) the last factor is \((-1)^{\Sw V}\) by the unramified twist rule at this normalization. For the unequal-depth tensor the unique break of the tensor is \(v=\max(t,u,h)\); its Swan \(4v\) is even. For \(d=2\) the pair Swan is \(4a-2\), even, and there are no wild invariants by the exclusion of the tame dual orbit proved above. Thus the arithmetic pair root cubes exactly. The same display shows \(w_J(Q_J)^2=w_F(Q)^6\) in the scalar-dominating case. This uses no assertion about single quadratic roots having sign-free cubic transport.

For the compact comparison use the cubic label result in the proof of Proposition~\ref{calcs:A1.1}. In either case if \(\Lambda\) is the original field label on its ramified quadratic field \(D\), its lifted label satisfies
\begin{equation*}
\fitmath{.987\linewidth}{\Lambda_J(z)=\Lambda(z)^3
          \qquad (z\in D^\times,\ v_D z\ \mathrm{even}).}
\end{equation*}
Indeed such an element is a product of a ground scalar and a principal unit, since \(D/F\) is totally ramified of degree two. On scalars use the true determinant of the restricted parameter and on principal units use the norm. The identity persists on these arguments after a determinant twist by the scalar, by norm transitivity. A chosen ordinary scalar coefficient for a positive height \(h\) remains a valid one at height \(e(J/F)h\). On increments of order greater than \(e(J/F)h/2\), the trace is in the ground ordinary domain by the tame trace ideal, and all nonlinear norm terms have ground order greater than \(h\) by the minor bound.

In the compact formula for unequal half-integral depths \(t>u\) the two resultant arguments both have order \(-4t\) in their respective ramified fields. At \(d=2\) both have the even order \(2-4a\) and the residual sum is one. The lifted leading residues are still distinct, so this remains the \(d=2\) case. In the scalar-dominating formula divided by \(w_F(Q)^2\), the high label is evaluated on a principal unit and the low label at an argument of order \(-4h\). These resultants commute with scalar extension by their determinant definition. The additive phases cube by the trace, and the squared reference cubes by the preceding arithmetic argument and rank-two scalar compatibility. Thus the compact pair root cubes exactly in every asserted case.

At the top of the tower the signed dihedral equality applies. The common descent gives the conductor and both Euler factors first, then equality of the roots by these power laws and the tame ratios. Unramified twists, dualizing the test if desired, and equal determinant scaling give the full local factors at every additive normalization.
\end{proof}

\begin{proposition}[Signed factors on a common ordinary group]\label{calcs:A2.9}\label{calc:303c}
Keep the preceding odd cubic tower and take two ramified quadratic compact types of the same odd Swan \(m=2a-1\). Suppose the quadratic companion distance of Lemma~\ref{calcs:A2.3} satisfies \(d\ge a+2\), including \(d=\infty\). Choose the common compact field \(E\) with opposite ordinary coefficients \(x,-x\), and let \(\Theta=\Lambda_x\Lambda_y\) on \(E^\times\). Then the signed quadratic comparison holds, also when \(q\equiv-1\bmod3\) and a primitive input becomes dihedral only over a nonnormal ramified cubic.
\end{proposition}
\begin{proof}
If \(\Theta\) is tame, the two inputs are on the tame dual orbit. Indeed \(\Theta\) is a tame ground norm pullback since the residue norm on units squares, a bijection in the dyadic residue field, and the norm of a quadratic ramified uniformizer has ground valuation one. The determinant twist by this character is trivial on the ordinary radical. The signed tame-dual comparison applies, with the nonnormal argument given in Lemma~\ref{calc:303d} below. Thus take \(\Theta\) wild, when both Euler factors are one. The tensor \(V\) has no wild invariants: otherwise its inputs would be tame dual twists by the wild irreducibility of the odd quadratic types and the one-dimensional intertwiner argument. In the common compact group a tame dual twist indeed forces \(\Theta\) tame, since the full intertwining group of the ordinary character at the given odd coefficient is the extended compact group. The compact answer is
\begin{equation*}
\fitmath{.987\linewidth}{w_N=\omega_y(-1)\, w_E(\Theta,\psi_x),\qquad
       \psi_x(t)=\psi_F\!\left(\Tr_{E/F}(t/(x-x^\sigma))\right)}
\end{equation*}
by the common-group Tate formula. Its exponent at the conductor-one ground normalization is \(2a-2+a_E(\Theta)\), which also equals \(\Sw V\) by scaling to the dihedral case.

At a cubic step \(J/F\) set \(E'=EJ\), and \(\zeta=\det\Ind_{J/F}1\), trivial for cyclic steps and unramified quadratic otherwise. The lifted actual quadratic labels may again be taken at \(x,-x\) by \eqref{calc:287a} and its unramified counterpart. Their product is exactly
\(\Theta_J=\Theta\circ N_{E'/E}.\)
On principal units this is the known unit lift and on \(J^\times\) it is the restricted determinant. For the remaining valuation use the standard factor at the shared coefficient. Each individual odd rank-two standard satisfies
\(w_J(R_J)=w_F(R)^3\,\zeta(\varpi_F)^m\)
by tame twisting and \(\lambda(J/F)^2=1\), with the trace additive character. In the compact formula for this standard the phase is \(\psi_F(\Tr_{E/F}x)\) times the inverse label value at \(x\), and similarly at \(-x\) for the second. Thus the two labels at \(x,-x\) each change from the cube by the same sign. The sign cancels in their product at \(x\) using central compatibility at \(-1\). Now \(v_{E'}x=-e(J/F)m\) is odd, while \(J^\times\) accounts for all even valuations and all tame units. This proves the assertion on the whole field group.

The conductor ideal of \(\psi_x\) has exponent \(1-m\), even: the different exponent of \(E/F\) is \(i+1\) and \(v_E(x-x^\sigma)=-m+i\) for its compact field break \(i\). The additive character in the upper Tate formula is \(\psi_x\circ\Tr_{E'/E}\). We claim that the induction constant \(\lambda(E'/E,\psi_x)\) is one. For a cyclic cubic this follows by pairing the two nontrivial inverse characters. In the nonnormal tame ramified case its permutation representation decomposes as \(1+\Ind_{E_2/E}\nu\), with \(E_2/E\) unramified quadratic and \(\nu\) a nontrivial tame cubic character of the cyclic totally ramified cubic over \(E_2\). Its restriction to \(E^\times\) is trivial by the determinant of the permutation representation. The induction constant of \(E_2/E\) is one since \(1-m\) is even. In the remaining rank-one Gauss sum the uniformizer factor is trivial and the normalized residue sum is one: in residue size \(q^2\), a nontrivial cubic character trivial on \(k^\times\), \(|k|=q\), has sum \(q-1\) on the nonzero trace-zero line \(k^\times\), and sum \(-1\) on each nonzero trace fiber by scaling and the vanishing total sum. The residue additive character is the trace pullback of a nontrivial one on \(k\). The resulting sum is \(q\), which gives the claim including its sign.

Induction and tame twisting for the wild character \(\Theta\) therefore give
\(w_{N,J}=w_N^3\,\zeta(\varpi_F)^{a_E(\Theta)} .\)
Indeed the upstairs discriminant character for \(E'/E\) is the restriction of \(\zeta\), and \(E/F\) is totally ramified. The unramified twist exponent is \(a_E(\Theta)\) modulo two because the additive exponent \(1-m\) is even. Also \(\omega_{y,J}(-1)=\omega_y(-1)^3\). On the arithmetic tensor the same cubic step gives \(w_{A,J}=w_A^3\zeta(\varpi_F)^{\Sw V}\). The signs coincide by the parity of \(2a-2+a_E(\Theta)\). The quotient therefore cubes at every step. The common descent now settles the individual sign and hence the full factors.
\end{proof}

\begin{lemma}[Signed descent on the tame dual orbit]\label{calcs:A2.10}\label{calc:303d}
Let two ramified quadratic types have equal odd Swan conductor and a common ordinary group, and suppose their product field label is tame. Their compact and arithmetic pair factors agree. The signed descent remains valid when the residue cardinality is \(-1\) modulo three and a primitive input requires a nonnormal cubic extension.
\end{lemma}
\begin{proof}
For the equal-depth ramified quadratic pair with a common ordinary group suppose \(\Theta\) is tame. The earlier proof over a field of square residue size uses a determinant-one odd extension. Here we supply the signed descent also when \(q\equiv-1\bmod3\), without requiring the squared theorem on this orbit.

Write the arithmetic tensor as \((1\oplus A)\chi\) with \(\chi\) tame (possibly unramified) and \(A=\Ad^0R\), and take the compact coefficient \(x\in E\) of order \(-m\), \(m=2a-1\), with the opposite coefficient \(-x\) on the dual. Thus \(\Theta=\chi\circ N_{E/F}\). The rank-two input \(R\) is wild-irreducible at odd Swan, so \(A\) has no wild inertia invariants, is self-dual and has determinant one. The local signed dihedral comparison at the top of the odd cubic tower determines \(\Sw A=m\). Indeed at \(\chi=1\) over the top field the conductor-one exponent from the compact common-group Tate formula is \(m_{\rm top}-1\), while the arithmetic exponent is \(\Sw(A_{\rm top})-1\). Both positive Swans scale by the tame ramification index; the rank-two restriction has its original coefficient by the lift used above. Consequently the full conductor and Euler factors agree also after all tame twists, since the \(A\)-part remains wild and the remaining line contributes the rank-one factors.

Consider a cubic step \(J/F\) with additive character of conductor ideal \(\pp_F\) and trace lift. In a cyclic step the permutation determinant and induction constant are both one. In a nonnormal step the permutation determinant is unramified quadratic, and the induction constant \(\lambda(J/F)\) is minus one. Indeed the same permutation decomposition as in the common-group proof gives the unramified quadratic induction of a tame cubic character whose restriction to \(F^\times\) is trivial. The rank-one Gauss sum is one after normalization as computed there, but the unramified quadratic induction constant is now \((-1)^1=-1\) by the ground additive exponent. Thus
\(w_J(A_J\chi_J)=w_F(A\chi)^3 .\)
For the nonnormal step this follows by applying the tame twisting formula to the rank-zero permutation difference against \(A\chi\): its determinant contributes \((-1)^m=-1\), precisely canceled by \(\lambda(J/F)^3=-1\). At the untwisted input \(w_F(A)\) is a sign by self-duality and determinant one.

The corresponding compact root after removal of \(w_F(\chi)\) is
\(\omega_R(-1)\,\chi([b]\,N_{E/F}(x)^{-1}),\)
where \(\omega_R=\det R\), \([b]\) is the Teichm\"uller lift and the residue character is \(t\mapsto(-1)^{\Tr_{k/\mathbf F_2}(bt)}\). Indeed \(\psi_x(t)=\psi_F(\Tr_{E/F}(t/(x-x^\sigma)))\) has conductor exponent \(1-m\). For a nontrivial tame residue character use the Tate shell at \(x\) in the common-group formula. Its residue additive character is the indicated one since \(\Tr_{E/F}(x/(x-x^\sigma))=1\). The tame multiplicative character there is the square of the ground residue character. In the sum substitute \(v=t^2\), so \(\Tr(bt)=\Tr(b^2v)\), and then rescale by \(b\). This gives exactly the extra multiplier \(\chi([b])\) relative to \(w_F(\chi)\), with the shell value \(\chi(N_{E/F}x)^{-1}\). For unramified \(\chi\) the same formula follows from the two additive exponents, since \(v_FN_{E/F}x=-m\). The central factor at \(-1\) is unchanged by a tame character in residue characteristic two.

Under the odd tower \([b]\) and \(N_{E/F}x\) embed unchanged: the trace additive character has the same embedded residue coefficient by residue trace and odd ramification index. The determinant and \(\chi\) pull back by norm. This proves the same cube law for the compact quotient. The signed dihedral theorem at the top now gives equality at \(\chi=1\) by odd descent of signs. For all tame characters use the unrestricted ratio argument preceding Proposition~\ref{calc:303b} on \(A\) and the displayed compact quotient. This completes the tame orbit for both residue congruences.
\end{proof}

\begin{proposition}[The companion sum under a ramified cubic extension]\label{calcs:A2.11}\label{calc:303e}
Let \(F/\mathbf Q_2\) have residue field \(k\) of size \(q=2^f\). For two ramified quadratic compact inputs of equal odd Swan \(2a-1\), keep the notation of Lemma~\ref{calcs:A2.2}. We prove the signed comparison in its remaining interval \(3\le d\le a+1\). The sign under a totally ramified cubic step \(J/F\), including a nonnormal step, is
\begin{equation}\label{eq:calculation-325}
\fitmath{.86\linewidth}{G_J=(-1)^{f(d-2)}G_F^3 .}
\end{equation}
The degree of the normalized sum changes from \(n=d-2\) to \(3n\). The only possible extra sign comes from a single residue-field quadratic form when \(n\) is odd.
\end{proposition}
\begin{proof}
\proofstep{1}{Polarization on the unit filtration}\hypertarget{proofstep:7284634}{}  Write \(E=F[X]\), \(E'=F[Z]\), with minimal polynomials \(T^2+p_X T+n_X,\ T^2+p_Z T+n_Z\). Set \(l=p_Z-p_X,\ M=n_Z-n_X,\ e=M+lX,\ e'=M+lZ\), so \(v_E e=v_{E'} e'=d\), and \(B(c+bX)=b\). We use
\begin{equation*}
\fitmath{.987\linewidth}{\begin{aligned}
 s(c+bX)&=c+b(Z+l),\qquad
 T_u(t)=B(X\bar e\,t/u),\\
 S(u)&=B(e(u-1))+B(u)T_u(1),\qquad
 \phi(v)=\psi_F(\varpi^{-a}v),\\
 P(u)&=\frac{\phi(S(u))}{\Lambda_x(u)\Lambda_y(s(u))},\qquad
 G_F=q^{-n/2}\sum_{u\in U_E^r/U_E^a}P(u),
                 \qquad r=a-n\ge1.
 \end{aligned}}
\end{equation*}
Here \(\bar e\) denotes quadratic conjugation. Put \(D=2a-n=a+r\), \(k_0=\lfloor D/2\rfloor,\ h_0=\lceil D/2\rceil\). At an arbitrary anchor \(u\in U_E^r\), for \(v_Et=b\ge r,\ v_Ew=c\ge r,\ b+c\ge D-1\), consider
\begin{equation}\label{eq:calculation-326}
\fitmath{.86\linewidth}{\frac{P(u(1+t)(1+w))P(u)}{P(u(1+t))P(u(1+w))}.}
\end{equation}
It equals one when \(b+c\ge D\). At \(b+c=D-1\) it is a perfect additive pairing of the two leading digits. In particular it is independent of the anchor.

For the proof, \(s\) preserves the filtration because \(v_Fl\ge1\). The ground-linear map \(s_u(t)=s(ut)/s(u)\) takes \(1\) to \(1\) and sends \(X\) to \(s(X)+B(u)\bar e'/s(u)\), since \(s(X)^2+p_Xs(X)+n_X=-\bar e'\). Thus \(s_u(X)^2+p_Xs_u(X)+n_X\) has order at least \(d\). Its multiplication error at \(t,w\) has order at least \(d+b+c-2\ge2a-1\), by expanding in \(1,X\). This kills the \(\Lambda_y\) contribution to \eqref{eq:calculation-326}: on that unit group its character is ordinary at \(y\) of order \(1-2a\), and the trace of an integral element is in \(\pp_F\) for a ramified dyadic quadratic. The first field character cancels identically.

For the additive argument one gets, modulo \(\pp_F^{a+1}\),
\begin{equation}\label{eq:calculation-327}
\fitmath{.86\linewidth}{B(etw)+M B(tw)-B(t)B(X\bar e\,w)-B(w)B(X\bar e\,t).}
\end{equation}
Indeed the linear term in \(S\) gives \(B(eutw)\). In the product term expand \(B(u(1+t)(1+w))\) by bilinearity and use
\((1+t)^{-1}=1-t/(1+t)\) and its \(w\)-analogue. The main terms are \(B(utw)T_u(1)\) and the two negative cross terms \(-B(ut)T_u(w),-B(uw)T_u(t)\). The term involving \(B(u)T_u(tw/((1+t)(1+w)))\) has ground value of \(E\)-order at least \(d+b+c\ge2a+1\). The other discarded terms have this same lower bound: \(v_E B(v)\ge v_Ev-1\), \(v_E T_u(v)\ge d+v_Ev\), and every extra positive increment gains at least one. This also permits replacing \(u\) by one throughout the main terms. Ground orders in \(E\) are even, and \(T_1(1)=M\). This proves \eqref{eq:calculation-327}. Each retained term has \(E\)-order at least \(d+b+c-1\), giving triviality when \(b+c\ge D\).

At the boundary \(d+b+c=2a+1\), changing either digit by a higher term has no effect, by \eqref{eq:calculation-327}. For even \(d\), \(M\) is the leading term of \(e\) and the two grades have opposite parities. Take \(t=t_1X,\ w=w_0\) with ground coefficients, interchanging them if necessary. Formula \eqref{eq:calculation-327} reduces to \(M t_1 w_0\). For odd \(d\), \(lX\) leads and both grades have the same parity. For \(t=t_0,w=w_0\) the result is \(l t_0 w_0\), and for \(t=t_1X,w=w_1X\) it is \(-l n_X t_1w_1\). In the latter case the two equal cross terms sum to a multiple of two at grade \(a\) and disappear; use \(X^2=-p_XX-n_X,\ v_Fp_X\ge1\). In all three expressions the leading argument has ground order \(a\) for nonzero leading digits. Consequently \eqref{eq:calculation-326} is a pairing of the form \((-1)^{\Tr_{k/\mathbf F_2}(Cvw)}\) with \(C\in k^\times\) in scalar residue coordinates \(v,w\).

\proofstep{2}{The stationary coset}\hypertarget{proofstep:7288308}{}  On \(U_E^{h_0}\) the function \(v\mapsto P(uv)/P(u)\) is a character by \eqref{eq:calculation-326}, trivial on \(U_E^a\). Call \(u\) stationary if this character is trivial. It depends only on \(u\bmod U_E^{k_0}\), since \(k_0+h_0=D\). The map from \(U_E^r/U_E^{k_0}\) to the character group of \(U_E^{h_0}/U_E^a\) just obtained is injective: if two representatives differ first at grade \(b<k_0\), varying grade \(D-1-b\in[h_0,a-1]\) distinguishes them by \eqref{eq:calculation-326}. Their cardinalities are both \(q^{k_0-r}\), so the stationary coset is unique. Summing over \(U_E^{h_0}/U_E^a\) kills every other coset. For any stationary representative \(u_*\), if \(n\) is even this gives \(G_F=P(u_*)\). If \(n\) is odd then \(h_0=k_0+1\), and
\begin{equation*}
\fitmath{.987\linewidth}{G_F=P(u_*)\,g,\qquad
       g=q^{-1/2}\sum_{v\in k}p(v),\qquad
       p(v)=P(u_*(1+t_v))/P(u_*),}
\end{equation*}
where \(t_v\) lifts \(v\) on grade \(k_0\). The formula is independent of the lifts by stationarity and \eqref{eq:calculation-326}. The polar pairing of \(p\) is exactly \((-1)^{\Tr(Cvw)}\) by \eqref{eq:calculation-327}. It follows that \(p(v)^2=(-1)^{\Tr(Cv^2)}\), so \(p(v)^3=\overline{p(v)}\). Orthogonality gives \(|g|=1\), and
\begin{equation}\label{eq:calculation-328}
\fitmath{.86\linewidth}{g^2=p(C^{-1/2}),\qquad g^4=(-1)^f.}
\end{equation}
Indeed \(\Tr(Cv^2)=\Tr(C^{1/2}v)\). In the double sum for \(g^2\) put the second argument equal to \(v+w\). The sum in \(v\) then vanishes except at \(w=C^{-1/2}\). The last assertion follows by squaring \(p(C^{-1/2})\).

\proofstep{3}{Transport of stationarity}\hypertarget{proofstep:7289973}{}  We give the argument also when the ramified cubic \(J/F\) is nonnormal. First, under an unramified extension \(F_s/F\) use the same coefficients and the norm-pulled principal characters. For every ground anchor \(u\) and every \(v=1+t\in U_{EF_s}^{h_0}\),
\begin{equation}\label{eq:calculation-329}
\fitmath{.86\linewidth}{P_{F_s}(uv)/P_{F_s}(u)
              = P_F(uN_{EF_s/E}v)/P_F(u).}
\end{equation}
Put \(z=N_{EF_s/E}(1+t)-1\) and retain this exact value in the first field character. The second field character has the correct norm as well, since
\begin{equation*}
\fitmath{.987\linewidth}{N_{E'F_s/E'}(1+s_u(t))-(1+s_u(z))\ \in\ \pp_{E'}^{2h_0+d-2}
           \ \subset\ \pp_{E'}^{2a}.}
\end{equation*}
Indeed \(s_u\) preserves the filtration, is unital and commutes with the unramified conjugations. Multiply the conjugates successively and apply the multiplication-error estimate preceding \eqref{eq:calculation-327} at each step. The character \(\Lambda_y\) is trivial at \(2a\) by its ordinary law. Replacing the two norms separately by their linear terms modulo \(U^a\) inside the individual field characters would be insufficient. For the additive phase the linearization at \(u\) is
\begin{equation*}
\fitmath{.987\linewidth}{S(u(1+t))-S(u)
   \equiv B(eut)+B(ut)T_u(1)-B(u)T_u(t)
                          \pmod{\pp_{F_s}^{a+1}}.}
\end{equation*}
All nonlinear terms have quadratic order at least \(d+2h_0-1\ge2a+1\), by the same bounds as in \eqref{eq:calculation-327}. Only here replace \(z\) by \(\Tr t\), since their difference has order at least \(2h_0\) and its linear contribution has order at least \(d+2h_0-1\). The linear expression commutes with trace, proving \eqref{eq:calculation-329} with the indicated norm. Here the full residue functions are the same well-defined functions on \(U^r/U^a\) as in the compact sum; for synthetic unramified lifts this follows from \eqref{eq:calculation-329} itself on \(U^a\), since its calculation uses only the displayed expression for \(P\) before taking the quotient. In particular a ground stationary representative remains stationary, and stationarity of a ground representative descends since unramified norm maps on principal unit grades are surjective by residue trace.

For the ramified cubic, use the coefficients \(x,y\) from \eqref{calc:287a}. Put \(a_J=3a-1\), \(b_0=\varpi_J^{a_J}/\varpi^a\); then \(X_J=b_0X,\ Z_J=b_0Z,\ l_J=b_0l,\ e_J=b_0^2 e\), and \(v_J b_0=-1\). Thus
\(d_J=3d-4,\qquad n_J=3n,\qquad r_J=3r-1,\qquad D_J=3D-2.\)
The functions \(s\) agree on embedded elements and \(S_J(u)=b_0 S(u)\), using the changed coefficient-of-\(X_J\) map. The phase argument after the additive scaling is unchanged before taking the trace. Hence \(P_J(u)=P_F(u)^3\) for embedded \(u\in U_E^r\), by \eqref{calc:287a}. In fact \eqref{eq:calculation-329} works verbatim for the full ramified cubic, including the nonnormal case. To check this take conjugates in its Galois closure, at most an unramified quadratic over \(J\). We use \(X_J=b_0X,\ Z_J=b_0Z\) to compute coordinates. The linear map \(s_u\) is the scalar extension of the same ground map since \(l_J=b_0l\). Its product error on two increments of grade at least \(h_{0,J}\) has grade
\(2h_{0,J}+d_J-2\ \ge\ 2a_J .\)
Thus in the second field character one can replace the product of all conjugates of \(1+s_u(t)\) by \(1+s_u(N(1+t)-1)\) exactly as before, with no assumption that the conjugates belong to \(J\) itself. The first field uses the norm exactly. The remaining linear phase after scaling is the scalar extension of the ground differential since \(S_J=b_0 S\) as a rational function in unscaled coordinates. Its discarded terms have quadratic order \(\ge d_J+2h_{0,J}-1\ge2a_J+1\), hence ground order over \(J\) at least \(a_J+1\). The same estimate permits replacing the trace increment by the norm increment in this phase. Finally \(N(1+t)-1\) has ground quadratic order at least \(\lceil h_{0,J}/3\rceil=h_0\), so the same ground linearization applies. Consequently
\begin{equation*}
\fitmath{.987\linewidth}{\frac{P_J(u(1+t))}{P_J(u)}
       =\frac{P_F(uN_{EJ/E}(1+t))}{P_F(u)}
             \qquad(v_{EJ}(t)\ge h_{0,J}).}
\end{equation*}
This proves transfer of the stationary anchor with no cyclic case division. For all these comparisons use the true principal norm law from the quadratic tame lifting proof, which precedes the pair calculation.

If \(n\) is even, the stationary evaluation now gives \(G_J=G_F^3\). If \(n\) is odd, \(k_{0,J}=3k_0\). The inclusion of the quadratic fields identifies the two residue grades at \(k_0,3k_0\), since the extension is totally ramified. All lifted digits can therefore be taken from the ground field, and \(P_J=P_F^3\) on these arguments. It follows that \(G_J=P_F(u_*)^3\overline g\), so \(G_J/G_F^3=g^{-4}=(-1)^f\) by \eqref{eq:calculation-328}. This proves \eqref{eq:calculation-325}.

\proofstep{4}{Comparison with the arithmetic sign}\hypertarget{proofstep:7294940}{}  The leading two resultant factors in the compact answer have the same valuation \(d-4a\) in their ramified quadratic fields. On embedded even valuations their label values cube by determinant compatibility and \eqref{calc:287a}. On odd valuations both have the same additional sign \(\zeta(\varpi_F)\) at a cubic step, where \(\zeta=\det\Ind_{J/F}1\), by the individual rank-two standard calculation in the common-group argument. These two signs cancel. The additive prefactor cubes by trace. Thus the quotient of the lifted compact root by the cube of the ground one is precisely \((-1)^{f(d-2)}\). For the arithmetic pair the twist by the tame permutation difference gives \(\zeta(\varpi_F)^{4a-d}\), since there are no wild inertia invariants and the Swan is \(4a-d\) by scaling to the dihedral case. This is the same sign: \(\zeta\) is unramified quadratic exactly when \(f\) is odd and the ramified cubic is nonnormal. In an unramified cubic step the arithmetic root cubes by tame twisting. For the compact sum, the fixed cosets for the order-three action are precisely the ground cosets by reduction on successive unit grades and exactness of fixed points on finite abelian two-groups. Their summands cube by \eqref{calc:287a}'s unramified counterpart. Every other orbit has three equal summands. The new normalization is \((q^{-n/2})^3\), so reduction at a prime over three gives \(G_J\equiv G_F^3\). Both sides are roots of unity of two-power order by the stationary evaluation and \eqref{eq:calculation-328}, since \(P(u_*)\) uses only principal characters and dyadic additive phases. Reduction is injective on these roots, proving cubing even when \(\sqrt q\) is irrational. Consequently the ratio cubes through the odd tower making both inputs dihedral. The common descent preceding Proposition~\ref{calc:303b} and the signed dihedral comparison at the top prove equality at the ground field. Together with the unequal-depth and common-group arguments this gives every individual dyadic rank-two by rank-two sign, including scalar translates.
\end{proof}

\subsection{Cubic constituents against quadratic tests}\label{app:A4}

The comparison here uses the standard cubic correspondence. The division at the two actual depths is valid over either characteristic. At equal even depth the calculation over the unramified cubic field is used for all residue characteristics.

We use \eqref{calc:299a} for conductors, \eqref{calc:302c} for depth
zero and Proposition~\ref{calcs:A4.3} for separated depths. In the
division arguments \(S\) is the actual tensor factor, so that
\(S=T^\vee\) in the notation of \eqref{calc:299a}. A common twist of
\(C,T\) thus acts by inverse characters on \(C,S\).

\begin{lemma}[Scalar factors on an ordinary vector]\label{calcs:A4.24}\label{calc:307bc}
For any rank \(j=2,3\) ordinary compact vector at coefficient \(G\) in a lattice chain of period \(e\), assume \(G\) has matrix order at least \(-r\), the vector is ordinary on grade \(\ell=\lfloor r/2\rfloor+1\) and has central character \(\omega\). Write \(d'=r/e\). Assume also that the slopes of its parameter are at most \(d'\). For a scalar \(\alpha\) of integer height \(T>3d'/2\) and a true ordinary coefficient \(A\), the standard calculation gives
\begin{equation}\label{eq:calculation-330}
\fitmath{.86\linewidth}{\frac{w(\pi\alpha)}{w(\alpha)^{j-1}w(\omega\alpha)}
                     =\psi(e_2(G)/A).}
\end{equation}
\end{lemma}
\begin{proof}
We use the inverse trace character, extended by zero, in the
Godement--Jacquet integral on grade \(b=\lfloor eT/2\rfloor+1\) with residual grade \(b'=\lceil eT/2\rceil\). Both are at least \(\ell\), as is \(eT-r\). On grade \(b\), the trace lies in \(\pp^{\lfloor T/2\rfloor+1}\) and the nonlinear determinant terms in \(\pp^{T+1}\). The Fourier cosets at \(A+G,A\) have identical residual subgroup, where the additional Fourier phase cancels against the ordinary action. The shift \(1+G/A\) lies in the ordinary group too. This uses only the vector's own character and invertibility of \(1+G/A\). With \(Z=\Tr G\), division by the identical one-dimensional calculation for \(\omega\alpha\) against \(\alpha\) therefore gives
\begin{equation*}
\fitmath{.987\linewidth}{\psi((Z^2-\Tr G^2)/A)
       \alpha\big(\det(1+G/A)/(1+Z/A)\big)^{-1}.}
\end{equation*}
Indeed \(\omega\) has the trace law on the scalar residual \(U^{\lceil T/2\rceil}\) and at \(1+Z/A\), since \(T-d'>d'/2\). The argument of \(\alpha\) has increment of order at least \(2(T-d')>T/2\). The degree-three determinant term and the denominator correction in its additive evaluation have order at least \(2T-3d'>0\). Newton's identity now gives \eqref{eq:calculation-330} exactly.
\end{proof}

\begin{lemma}[Scalar variation of a cubic parameter]\label{calcs:A4.28}\label{calc:307bi}
Let \(C\) be a positive-depth scalar-minimal cubic parameter, with ordinary coefficient \(\beta\), principal field character \(\Lambda\), and conductor-one additive character. For a scalar character \(\mu\) of smaller integral height and ordinary coefficient \(y\),
\[
\frac{w(C\mu)}{w(C)}
=\psi_F(3y)\Lambda(1+y/\beta)^{-1}
\mu(N(\beta+y))^{-1}.
\]
The same ordinary-vector construction supplies the quadratic reference vector used in the ensuing pair comparisons.
\end{lemma}
\begin{proof}
Let \(C\) be scalar-minimal cubic of positive depth \(h\), with minimal coefficient \(\beta\) and principal field character \(\Lambda\), for an additive character of conductor ideal \(\pp_F\). Write
\begin{equation*}
\fitmath{.987\linewidth}{P_\beta(Y)=N(1+Y/\beta)=1+A Y+D Y^2+cY^3,\qquad
 A=\Tr\beta^{-1},\quad c=N\beta^{-1},\quad D=c\Tr\beta .}
\end{equation*}
For a scalar character \(\mu\) of height at most an integer \(a<h\), take an ordinary coefficient \(y\) on \(U_F^{\lfloor a/2\rfloor+1}\), allowing zero. The standard inverse-trace test gives
\begin{equation}\label{eq:calculation-331}
\fitmath{.86\linewidth}{\frac{w(C\mu)}{w(C)}
 =\psi_F(3y)\Lambda(1+y/\beta)^{-1}\mu(N(\beta+y))^{-1}.}
\end{equation}
Indeed apply the inverse-trace test of Lemma~\ref{calc:307bc} to the ordinary subgroup of grade \(j_+\) in the proof of Proposition~\ref{calcs:A4.3}, comparing shifts \(\beta+y,\beta\). Both have residual subgroup of grade \(j_-\); on this entire subgroup the extra determinant character is linear at \(y\), since the trace has order \(\ge h/2>a/2\) and the nonlinear terms have orders \(\ge h>a\). Its phase cancels the extra Fourier phase. The shift quotient belongs to \(U_{F[\beta]}^1\) which acts on the compact type by the simple character \(\Lambda\), also at even level. In the residual matrix coefficient the relative field unit can be taken on the type vector, since the two commuting shifts differ by that unit. The determinant powers and measures coincide and the untwisted direct test is nonzero. This proves \eqref{eq:calculation-331} without any scalar action assertion about the whole multiplicative field. The formula also holds directly for a tame cubic induction with an ordinary coefficient of the inducing character in place of \(\beta\), by exactly this calculation with the one-dimensional Tate test on that field and cancellation of induction constants.
The identical compact argument in rank two replaces \(3\) by \(2\).

\proofstep{1}{The quadratic reference vector}\hypertarget{proofstep:7317335}{}  Let a scalar-minimal quadratic test have positive depth \(t\), with minimal coefficient \(\Gamma\) for the opposite character \(\psi_F^{-1}\), and centre \(\eta\). Put \(z=\Tr\Gamma\), \(b=\det\Gamma\); thus \(\eta(1+s)=\psi_F(-zs)\) on the ordinary subgroup.
In the quadratic basis \(1,\Gamma\) the companion is \(\left(\begin{smallmatrix}0&-b\\1&z\end{smallmatrix}\right)\). Its chain weights in ground orders are \(0,-t\). Take the genuine normalized opposite Whittaker vector ordinary on grade \(>t/2\) in ground orders, by the ordinary compact construction of the quadratic test vector. Thus on lower matrices \((y,0;x,v)\) with \(y-1,v-1\) of orders \(>t/2\) and \(x\) of order \(>3t/2\), its value is
\(\psi_F(bx-z(v-1)).\)
For \(1\boxplus\eta\) the same law with \(b=0\) is available on the same chain. Indeed use the opposite Borel with diagonal characters \(1,\eta\), and the section supported on that Borel times the ordinary subgroup with right character at the companion with \(b=0\). The intersection law is the central trace law at \(z\). On the upper group the support is exactly the ordinary upper congruence, by lower elimination, giving a nonzero Whittaker integral at one. Normalize it there.
\end{proof}

\subsubsection{Scalar minima and the compact vectors}

The following divisions work in either field characteristic.
Only the case \(p=2\) requires a cubic inducing field for a fractional
cubic depth. In that case the cubic \(E/F\) is tame. Even for a
purely inseparable quadratic compact field \(K/F\) in characteristic
two, \(KE/K\) is separable of degree three and all norms down to
\(E\) are determinants of multiplication. The quadratic transport
in Proposition~\ref{prop:tamelabel} uses the norm down to \(K\). For odd residue characteristic we restrict the cubic
parameter to a quadratic extension. In particular, in characteristic
three the cubic algebra \(E=F[U]\) on the compact side need not be
a separable inducing field. Its trace and norm below are the trace
and determinant of multiplication. If \(J/F\) is quadratic, the
algebra \(E\otimes_F J\) is a field by coprimality, and \(EJ/E\)
is separable quadratic. The norm used for descent is the norm of
this last extension.

\begin{lemma}[Scalar minima and ordinary vectors]\label{calcs:A4.29}
Let \(C\) be a scalar-minimal cubic of depth \(h=n/3>0\).
For odd \(p\) its restriction to a quadratic extension \(J/F\)
is irreducible and scalar-minimal of depth \(e(J/F)h\).
For \(p=2\) it is induced from a character of a tame cubic extension.
The positive-depth minimal types of ranks two and three used below admit
a Whittaker vector with the ordinary law on \(H^+\), supported on
\(N F[G]^\times H^-\), in the notation of the proof.
\end{lemma}
\begin{proof}
For odd \(p\), quadratic restriction preserves irreducibility by
Clifford theory, since the index is two and the rank is three.
Tameness multiplies the depth by \(e_0=e(J/F)\).
If \(3\nmid n\), the new depth still has denominator three and no
scalar character can lower it. If \(3\mid n\), in any residue characteristic the compact type at
the minimum has a regular unramified leading residue. An unramified
character of order three is trivial on the determinants of its
inducing group. Twist compatibility and Proposition~\ref{prop:inertia}
therefore give unramified cubic induction. A decrease in the height of its inducing character by a ground norm twist would decrease the cubic depth. Thus the leading ordinary residue is nonground (use the trace pairing), and remains of degree three under the indicated restriction. Indeed a tame quadratic extension acts on the leading
residue by a nonzero ramification multiplier and residue extension
of degree dividing two. Neither operation can turn a degree-three
residue into a ground residue. The same argument applies to an
integral quadratic minimum under unramified cubic extension. At \(p=2\) a cubic of fractional slope is induced from a tame totally ramified cubic. Indeed the wild characters have dimension one by the prime-to-two dimension. An invariant wild character extends across the tame quotient and would leave a tame cubic, of unramified induction type. Indeed the obstruction with coefficients in its finite two-power image vanishes by prime-to-two tame inertia and cohomological dimension one of the procyclic residue group. Otherwise the stabilizer has index three and cannot be unramified by the slope. The integral case was dealt with above.

For the compact vector use the chain at \(1,G,\ldots,G^{j-1}\) and put \(H^+=1+\frP^{\lfloor er/2\rfloor+1}\), \(H^-=1+\frP^{\lceil er/2\rceil}\) at depth \(r>0\), period \(e\). The support for the prime-rank ordinary seed is in \(N F[G]^\times H^-\). An element of \(F[G]^\times H^-\) fixing the first vector belongs to \(H^-\), since that vector is the field element 1 and its displacement by \(H^-\) has field order \(\ge\lceil er/2\rceil\). This proves the needed intersection with \(N\). For clarity we verify the middle grade and the strict
mirabolic cut directly. Write \(n=er\). For \(n=2a\)
the commutator pairing on
\(\frP^a/\frP^{a+1}\) is given by
\(\psi_F(\tr(G[X,Y]))\). Its radical is the field grade:
by matrix trace duality it is the graded centralizer of \(G\).
For \(e=1\) this follows from regularity of the leading residue.
Otherwise \(e=j=3\), since a minimal ramified quadratic level
is odd. There is one allowed position per column on this
three-dimensional grade. The leading \(G\) permutes the
three graded lines cyclically with nonzero entries. Commutation
therefore determines all three entries from one, and the
one-dimensional field grade already commutes. This argument
includes inseparable compact cubic fields in characteristic
three.

The upper space is isotropic by the Hessenberg form and
meets the radical trivially by the first vector. It has
dimension \(j(j-1)/2\) for \(e=1\), and dimension one
for \(e=3\): with weights \(0,-n,-2n\) the only upper
position of grade \(a\) is \(13\). Thus it is maximal
isotropic modulo the radical. The ordinary upper character
on \(N\cap H^+\) extends by the generic character, and
the middle pairing moves any upper eigencharacter to this
one. Use a corresponding unit vector on both sides of the
compact coefficient and average on the left over \(N\),
normalizing at one. The intersection just proved ensures
that this is a Whittaker vector with the stated support,
whose restriction to the type group is the chosen matrix
coefficient. At odd level use the character directly.

In rank three on lower representatives \(\diag(g,1)\)
the last covector first forces the field multiplier into
\(U_{F[G]}^{\lceil n/2\rceil}\), as in
Proposition~\ref{calcs:A4.3}. Upper elimination thus
puts the lower representative in \(H^-\). At even level a
nonzero coefficient requires the middle digit to be in the
upper space plus the radical, by commuting with the upper
eigencharacter. Its last row is zero, whereas every nonzero
field digit has nonzero last row, being a shift isomorphism
on the graded lattice. The digit is therefore upper and
lower triangular with zero diagonal, hence zero. Thus the
lower representative lies in \(H^+\), giving the strict cut
also for \(n=2\).
\end{proof}

\subsubsection{Bounds for the two divisions}
We record the bounds used in the two calculations below. In Proposition~\ref{calcs:A4.30} after removing the row from \(B(g)nM_{P(U)}\), use the preceding first-vector assertion on \(\diag(1,H)\), since right translation by a field element preserves the supporting group. Triangular elimination gives the three weak inequalities used there. Entrywise, multiplication by \(P(U)\) on the three basis vectors and projection onto the last coordinate gives \((1,-s,d-\tau s-b)\), and applying \((z_0,z_1,z_2)\mapsto(z_0+bz_2,z_1+az_2)\) gives zero on the first vector and the columns \(-Q(V),-Q(V)(V-s)\) on the other two. This checks the order of the factors in \(D\), also for the two reference polynomials and the perturbed matrices in Proposition~\ref{calcs:A4.31}. Only \(2(h-t)>0\) is needed to remove the remaining phase in Proposition~\ref{calcs:A4.30}. When \(t=0<h\), formula~\eqref{calc:302b} already suffices.

Conversely, in Proposition~\ref{calcs:A4.31} the two projections give strict support \(D>3h/2,\ L>h/2\). In the perturbation calculation \(2(t-h)>0\) alone puts the linearized matrix ratio in the ordinary group and its quadratic remainder above \(t\). For the two original additive averages, the annihilators of the perturbation lattices are exactly the strict ideals \(v(x)>3t/2,\ v(v-1)>t/2\), including a half-integral \(t\). The remaining \(u\)-test follows by conjugating the upper generic subgroup by \(\diag(u,1)\). The resulting positive average avoids division by a possibly zero original integral at every depth. At \(h=t\) odd the weak support bounds in the first calculation become strict by integrality, including \(h=t=1\). Equal even positive depth already has \(n\ge6\).

The precision needed to recover the linear coefficient of
\(N(1+Y/G)\) is proved in Step~(3) of Proposition~\ref{calc:307bl}, including the small values
of \(n\).

\emph{The pair functional equation in the two divisions.}
For ranks \(3,2\) take Whittaker functions \(W,W'\) for
\(\pi,\pi'\) with characters \(\psi_F,\psi_F^{-1}\), respectively.
Write \(d_sg=|\det g|^{s-1/2}dg\) on
\(N_2(F)\backslash\GL_2(F)\) and
\(B(g)=\left(\begin{smallmatrix}0&1\\ g&0\end{smallmatrix}\right)\)
with column widths \(2,1\). As an identity of meromorphic
functions of \(s\) the adjacent-rank equation reads
\[
 \int W(B(g))W'(g)\,d_sg
  =\gamma(s,\pi\times\pi',\psi_F)
      \int W(\diag(g,1))W'(g)\,d_sg .
\]
Indeed in \cite[(2.7.2)]{JPSS} we have \(j=k=0\),
\(w_{3,2}=I_3\) and \(\omega_{\pi'}(-1)^2=1\).
In the dual integral put \(g=w_2\,{}^t x^{-1}\), with \(w_i\)
the reversing permutation matrix. Then
\(w_3\diag({}^t x^{-1},1)=B(g)\).
This substitution preserves the quotient measure, sending
the upper coordinate to its negative, and inverts the absolute
determinant. A right translate of \(W\) occurs on the right of
both matrix arguments. Write \(\eta=\det S\) and
\(\delta=\det C\) for the determinants of the quadratic and
cubic parameters. The normalized reference inductions
\(1\boxplus\eta\) and \(1\boxplus1\boxplus\delta\) are of
Whittaker type. By \cite[Proposition~2.3, Theorem~3.1(i) and
\S\S5.1--5.4]{JPSS}
their respective pair factors are products of standard character
twists. The Euler factors of those twists and their duals are one,
so at the centre the products are exactly the denominators in
\eqref{eq:calculation-332} and \eqref{eq:calculation-335}.

\begin{proposition}[Quadratic tests below the cubic depth]\label{calcs:A4.30}\label{calc:307bl}
Let \(C\) be a scalar-minimal cubic parameter of positive depth \(h\), and let \(S\) be an irreducible quadratic parameter of depth \(t<h\). Then the locally matched compact and arithmetic pair factors agree, including their individual signs:
\[
\gamma(s,\pi_C\times\pi_S,\psi)
=\gamma(s,C\otimes S,\psi).
\]
The assertion includes depth-zero tests and scalar translates of quadratic minima.
\end{proposition}
\begin{proof}
Write \(n=\Sw(C)=3h\). If a character \(\nu\) lowers the quadratic
depth \(t\), it has depth \(t<h\). Thus \(C\nu^{-1}\) still has
minimal depth \(h\), and \((C\nu^{-1})\otimes(S\nu)=C\otimes S\).
We may therefore minimize \(S\). If its new depth is zero apply
\eqref{calc:302b}. Henceforth \(0<t<h\).
We use unitary data, additive conductor \(\pp_F\), and \(S\) as the actual tensor factor.

Write \(U\) and \(-V\) for genuine compact coefficients of \(C,S\) at \(\psi_F\), with polynomials
\begin{equation*}
\fitmath{.987\linewidth}{Q(X)=X^3-\tau X^2-dX-B\quad\text{for } U,\qquad
 P(X)=X^2-aX-b\quad\text{for } V .}
\end{equation*}
Write \(E=F[U], K=F[V]\), and \(\Lambda,\Theta\) for the type scalars on ground times principal field units. Set \(\eta=\det S\), \(P_0(X)=X(X-a)\). The formula is
\begin{equation}\label{eq:calculation-332}
\fitmath{.86\linewidth}{\frac{w(CS)}{w(C)w(C\eta)}
 =\Lambda\!\left(\frac{P(U)}{P_0(U)}\right)^{-1}
          \Theta(-Q(V))^{-1}\eta(-Q(a)).}
\end{equation}
The arguments of the field labels belong to their indicated domains because \(h>t\).

\proofstep{1}{Compact comparison by polynomial division}\hypertarget{proofstep:7326436}{}  We use the bases \(1,U,U^2\) and \(1,V\), with the cubic and opposite quadratic vectors of Lemma~\ref{calcs:A4.29}. Changing from the cubic basis in the proof of Proposition~\ref{calcs:A4.3} multiplies all basis elements by the same field element. Compare with \(1\boxplus\eta\) on the same quadratic chain, ordinary at the negative of the companion \(V_0\) of \(P_0\), using the opposite Borel section in Lemma~\ref{calc:307bi}. Right-translate the cubic seed respectively by \(n=1+bE_{13}+aE_{23}\) and \(n_0=1+aE_{23}\). The original lower representatives \((y,0;x,v)\) have diagonal increments of orders \(>h/2\) and \(x\) of order \(>3h/2\). The extra phase \(\psi_F(bx+av)\) cancels the test phase \(\psi_F(-bx-a(v-1))\) up to the same constant as in the reference. Thus the original integrals agree and are nonzero.

Polynomial division by the quadratic companion polynomial gives the lower block before left multiplication by \(g\) as \(M_{-Q(V)}n_2(\tau-a)\). Thus with \(s=a-\tau,\ l=(-Q(V))^{-1},\ D=n_2(s)M_l\):
\begin{equation*}
\fitmath{.987\linewidth}{B(g)nM_{P(U)}
 =\begin{pmatrix}1&r\\0&H\end{pmatrix},
 \qquad H=gD^{-1},\qquad r=(-s,d-\tau s-b).}
\end{equation*}
The subscript-zero version sets \(b=0\) and uses \(V_0\) throughout. The determinants of \(D,D_0\) have the same absolute value. At common \(H\) the cubic factors after removing the row differ by the first label in \eqref{eq:calculation-332}: only the quotient of the two field elements must act scalarly. Indeed put \(Z=\diag(1,H)\) and denote the cubic vector by \(W\).
After removing the row the two values satisfy
\[
 W(ZM_{P(U)}^{-1})
   =\Lambda(P(U)/P_0(U))^{-1}W(ZM_{P_0(U)}^{-1}).
\]
Neither individual matrix is required to act by a scalar.
Both right translations preserve the supporting set
\(N_3 E^\times H^-\), since field multiplication shifts the chain.
The substitutions \(g=HD,HD_0\) are right translations on
\(N_2\backslash\GL_2(F)\), hence preserve its quotient measure.
More explicitly, the chart \(g=n_2(z)(y,0;x,v)\) omits only
the null set \(g_{22}=0\). Its additive Jacobian is \(|v|\),
so the quotient density is proportional to
\(|y|^{-2}|v|^{-1}\,dy\,dx\,dv\), constant on the unit boxes. On lower representatives \(H=(y,0;x,v)\), the first-vector argument gives diagonal increments of orders \(\ge h/2\), \(v_F x\ge3h/2\). The two removed row phases differ by \(\psi_F(bx/(yv))\).

The test at \(g=HD\) contributes \(\Theta(l)\) times its value at \(H n_2(s)\). For the reference \(M_{l_0}\) acts on its section by \(\eta((-Q(a))^{-1})\): it is lower triangular with diagonal entries \(1/B,(-Q(a))^{-1}\) of equal absolute value. After central extraction it belongs to the chain units, since \(V_0\) has chain order \(\ge-t\) and \(h>t\). It normalizes the ordinary subgroup and its character by commuting with \(V_0\). The stated scalar follows directly from the inducing law. On \(H n_2(s)\) remove the common upper factor by left elimination. The lower entries are \(x,\ v+sx,\ yv/(v+sx)\), and the diagonal increments still have orders \(\ge h/2\), since \(v_Fs\ge-h\). Thus the two ordinary quadratic phases differ by \(\psi_F(-bx)\). This elimination avoids requiring ordinariness of an uncleared upper entry. The residual discrepancy \(bx(1/(yv)-1)\) has order \(\ge2h-2t>0\). All changes in the quotient measures and the functional-equation signs are common. This proves \eqref{eq:calculation-332} compactly.

\proofstep{2}{Scalar tests used for transport}\hypertarget{proofstep:7329260}{}  For a minimal compact coefficient \(G\) of depth \(r>0\) in rank \(j=2,3\), write \(\Omega\) for its principal field scalar and \(\delta\) for the centre. Here \eqref{eq:calculation-331} refers to Lemma~\ref{calc:307bi}. When using the determinant \(\eta\), the coefficient \(-a\) is required only on units of grade \(>t/2\), or \(>e_0t/2\) after a tame lift of index \(e_0\). This follows by the ordinary law at the centre, even if the actual height of \(\eta\) is smaller. The residual subgroup in the lower scalar calculation is strictly inside this range since \(h>t\). The lower scalar formula is \eqref{eq:calculation-331}, replacing \(3\) by \(j\). For a scalar \(\mu\) of height \(a'>r\), ordinary at \(y\), the companion higher formula is
\begin{equation}\label{eq:calculation-333}
\fitmath{.86\linewidth}{\frac{w(R\mu)}{w(\mu)^j}
   =\delta(y)^{-1}\psi_F(\Tr G)
      \Omega(1+G/y)^{-1}\mu(N(1+G/y))^{-1}.}
\end{equation}
Indeed compare the inverse-trace tests at \(G+y,y\) as in \eqref{eq:calculation-330}, with subgroup of chain grade \(\lfloor ea'/2\rfloor+1\) and residual grade \(\lceil ea'/2\rceil\), where \(e\) is the period. The residual grade is strictly above \(er/2\), so the compact character cancels the additional Fourier phase. The shift unit now need only belong to the principal field units, where the type acts by \(\Omega\). For a tame induction from a character \(\xi\) of a field of the same degree, \eqref{eq:calculation-333} holds with a true ordinary coefficient of \(\xi\), \(\Omega=\xi\) on principal units. Compare the Tate tests for \(\xi\mu_{\rm field}\) and \(\mu_{\rm field}\) at \(G+y,y\), and include the factor of the tame permutation representation against \(\mu\). The latter relative to \(w(\mu)^j\) is its determinant evaluated inversely at \(y\), by tame twisting, so together with \(\xi(y)^{-1}\) it gives \(\delta(y)^{-1}\).

A character \(\nu\) of height strictly less than \(r/2\) changes the standard at any twist \(\mu\) of height \(\le r\), ordinary at \(y\), by \(\nu(N(G+y))^{-1}\). In the case of equal height \(r\) the coefficient is unramified with regular nonground leading residue, so \(G+y\) retains its order and is a chain shift. We use identical inverse-trace tests at \(G+y\): the extra low twist kills determinants of the entire residual subgroup and contributes only this constant. This comparison requires no scalar action of a nonprincipal field unit. The Tate version holds as well. In particular the polarization with \(\nu\) is \(\nu(N(1+y/G))\).

We use the following elementary consequence to read the principal field character once \(G\) is fixed. The arguments \(1+y/G\) for ground \(v(y)>-r\) and \(1+G/y\) for \(v(y)<-r\), together with ground principal units, generate the principal field units topologically. In the totally ramified case the grades are respectively the classes of \(er,-er,0\) modulo the prime degree \(e=2,3\), and the residues span each indicated grade. In the unramified case the leading unit and its inverse with \(1\) span the residue field, by degree at most three. In using \eqref{eq:calculation-331}, \eqref{eq:calculation-333} one needs only \(y\) of negative valuation: the missing arguments \(1+y/G\) for integral \(y\) are already ordinary on both sides with the same trace law. Thus the scalar standards and centre recover the full principal field character.

\proofstep{3}{Aligning cubic coefficients}\hypertarget{proofstep:7332685}{}
For odd \(p\), let \(J/F\) be a quadratic extension of ramification
index \(e_0\). Compare \(U\) with a compact coefficient \(U'\)
of \(C_J\), scalar-minimal of depth \(e_0h\) by
Lemma~\ref{calcs:A4.29}. Use \(\psi_J=\psi_F\circ\Tr_{J/F}\),
of conductor ideal \(\pp_J\) since \(J/F\) is tame.
For \(p=2\) put \(J=F,\ e_0=1\) and take \(U'\) to be an ordinary
coefficient of \(\xi\) in a tame presentation
\(C=\Ind_{E_0/F}\xi\) as in Lemma~\ref{calcs:A4.29}.
In the unramified case its leading residue is regular by minimality.

Put \(A=\Tr U^{-1},\ c=N(U)^{-1},\ D=c\tau\), so that
\[
 f(Y)=N(1+Y/U)=1+AY+DY^2+cY^3 .
\]
Use primes for the corresponding quantities over \(J\).
All traces and norms of compact field elements are matrix traces
and determinants of multiplication. They commute with extension of
scalars, also when \(E/F\) is inseparable in characteristic three.
For odd \(p\) the compact representation over \(J\) is the one
assigned to \(C|_{W_J}\) by the rank-three standard correspondence
over \(J\). Only standard character twists enter Steps~(2)--(4).
No identity for a Rankin--Selberg pair under quadratic extension
is needed. These steps place no condition on the relative sizes
of the two depths, so the transport also applies in
Proposition~\ref{calcs:A4.31}.
We prove
\begin{equation}\label{eq:calculation-334}
 \begin{aligned}
 v_J(c'/c-1)&\ge e_0h/2,\\
 v_J(\Tr U'-\tau)&\ge-e_0h/2,\\
 v_J(A'-A)&\ge3e_0h/2 .
 \end{aligned}
\end{equation}

\emph{The norm and trace.}
For depth \(r\) the variations at zero by characters of height
\(<r/2\) determine \(N(G)\) modulo \(U^{\lceil r/2\rceil}\)
by Step~(2). The centre on units of grade \(>r/2\) determines
\(\Tr G\) modulo \(\pp^{-\lfloor r/2\rfloor}\) by additive duality.
This proves the first two bounds when \(J=F\), comparing the
compact and Tate formulas. The determinant of the tame permutation
representation is trivial on principal units. For quadratic \(J/F\)
the centre pulls back by \(N_{J/F}\), giving the same trace bound
upstairs. Indeed for \(v_J(x)>e_0h/2\) the term \(N_{J/F}x\)
in \(N_{J/F}(1+x)\) has order \(>h\).

Write \(\sigma\) for the nontrivial automorphism of \(J/F\) and
\(\kappa=\kappa_{J/F}\). For a character \(\mu\) write
\(\mu_J=\mu\circ N_{J/F}\). Induction in virtual dimension zero gives
\[
 \frac{w_J(C_J\mu_J)}{w_J(C_J)}
  =\frac{w_F(C\mu)}{w_F(C)}
   \frac{w_F(C\kappa\mu)}{w_F(C\kappa)} .
\]
For \(\mu\) of height \(<h\) these two ground ratios coincide by Step~(2),
since \(N(U+y)/N(U)\) is a principal unit for its coefficient \(y\).
In particular the low variations give
\(N_{J/F}(c'/c)\in U_F^{\lceil h/2\rceil}\).
Moreover \(c'/c\) is fixed modulo \(U_J^{\lceil e_0h/2\rceil}\)
by \(\sigma\), since \(C_J\) and \(\psi_J\) are invariant.
Its residue is one. Indeed for any tame character \(\rho\) of
\(J^\times\), the tame virtual representation
\(\Ind_{J/F}\rho-\Ind_{J/F}1\) has determinant
\(\rho|_{F^\times}\). Subtract \(\rho|_{F^\times}-1\) from that virtual representation.
The result is tame of rank zero and determinant one. Applying
\cite[Theorem~4.6]{DeligneHenniart} against \(C\) and using induction
identifies the variation of \(C_J\) at \(\rho\) with that of \(C\)
at \(\rho|_{F^\times}\). Step~(2) gives \(\rho(c')=\rho(c)\).
Now \(u=c'/c\) satisfies
\[
 u^2=N_{J/F}(u)\,u/\sigma(u)\equiv1
      \pmod{\pp_J^{\lceil e_0h/2\rceil}} .
\]
As \(u+1\) is a unit, this proves the first bound. The same tame
argument applies to \(C\mu\) for \(\mu\) of height \(h\) when
\(h\) is integral, using the shifted coefficient \(U+y\).

\emph{Recovering the linear term.}
For a cubic of depth \(r\) with coefficient \(G\), put
\(\ell=\lfloor r\rfloor,\ M=\lceil3r/2\rceil-\ell\) and
\(f_G(Y)=N(1+Y/G)\). For \(\ell=0\) we already have
\(v(\Tr G^{-1})\ge\lceil r\rceil=\lceil3r/2\rceil\).
Otherwise choose \(v(y)=-\ell\), a character \(\mu\) with ordinary
coefficient \(y\) on units of grade \(>\ell/2\), and any character
\(\nu\) of height \(b_\nu<M\). For the corresponding parameter \(R\)
we claim
\[
 \frac{w(R\mu)w(R\nu)}{w(R)w(R\mu\nu)}=\nu(f_G(y)).
\]
If \(b_\nu<r/2\), this follows by low variation at \(G\)
and \(G+y\). The only remaining possibility is
\(r=2j+5/3,\ \ell=2j+1,\ b_\nu=j+1\), with \(j\ge0\).
Indeed \(r=\ell+s/3\) with \(s=0,1,2\), and
\(M=\lceil(\ell+s)/2\rceil\). For nonintegral \(r\), the integrality
of \(3r\) gives \(b_\nu\le \ell,\ b_\nu\le3r/2-\ell-1/2\). Hence
\[
 2r-\ell-b_\nu>r/2,\qquad 2r-\ell-2b_\nu\ge 1+\ell-r>0 .
\]
Choose a coefficient \(z\) for \(\nu\) of order at least \(-b_\nu\),
taking \(z=0\) for a tame character. On grades \(>\ell/2\) the
product has coefficient \(y+z\), even if its height drops.
Applying \eqref{eq:calculation-331} three times gives
\[
 \Omega\!\left(1+\frac{yz}{G(G+y+z)}\right)^{-1}
 \mu\!\left(N\left(1+\frac{z}{G+y}\right)\right)
 \nu\!\left(N\left(1+\frac{y}{G+z}\right)\right).
\]
The first factor has phase \(-\Tr(yz/(G+y+z))\) by the first
inequality. The second has phase \(\Tr(yz/(G+y))\), since
\(r-b_\nu>\ell/2\). Their sum is the trace of
\(yz^2/((G+y)(G+y+z))\), of order at least
\(2r-\ell-2b_\nu>0\). Finally,
\[
 \frac{1+y/(G+z)}{1+y/G}=1-\frac{yz}{(G+z)(G+y)} .
\]
The increment has order at least \(2r-\ell-b_\nu>b_\nu\), so the
last factor is \(\nu(f_G(y))\). The same calculation applies
to norm lifts of these tests, with \(r,\ell,b_\nu\) all multiplied by
\(e_0\). Indeed trace preserves the ordinary law and the nonlinear
norm term is beyond the character height, as for the centre above.

For two coefficients over the same base with equal standards and
centre, the claim gives agreement of \(f_G(y)\) modulo \(\pp^M\).
By the first two bounds their \(D,c\) differ by terms of orders
at least \(5r/2,7r/2\), respectively. Since
\[
 7r/2-3\ell\ge5r/2-2\ell\ge3r/2-\ell>M-1 ,
\]
the linear coefficients agree to order at least \(M+\ell\).
This proves the last bound of \eqref{eq:calculation-334} for \(J=F\).
For quadratic \(J/F\), apply this comparison over \(J\)
to \(U'\) and its conjugate. Their standards agree by invariance
of \(C_J,\psi_J\). Consequently
\(\bar A=(A'+\sigma(A'))/2\) satisfies
\(v_J(A'-\bar A)\ge3e_0h/2\).

Now use \(r=h\). If \(\ell=0\), both \(A\) and \(\bar A\) have
ground order at least \(\lceil h\rceil\), which suffices.
Otherwise lift the tests just used to \(J\). Induction gives the
square of the ground quotient in the claim. For nonintegral \(h\)
all twists there have height below \(h\). For integral \(h\) the
low variations at \(U\) and \(U+y\) are unchanged by \(\kappa\).
Thus
\[
 N_{J/F}f'(y)\equiv f(y)^2\pmod{\pp_F^M}.
\]
In the norm replace \(f'(y)\) by
\(g(y)=1+\bar A y+Dy^2+cy^3\). The error has ground order
at least \(3h/2-\ell>M-1\), so its trace and norm contributions
vanish modulo \(\pp_F^M\). Both \(g(y)\) and \(f(y)\) are units
with the same residue. This is immediate for \(\ell<h\), and for
\(\ell=h\) follows by the tame variation argument above at the
shifted and unshifted coefficients. As \(p\) is odd,
\(g(y)^2\equiv f(y)^2\) gives \(g(y)\equiv f(y)\) modulo
\(\pp_F^M\). Thus \(v_F(\bar A-A)\ge M+\ell\), as required.

\emph{Changing the compact coefficient.}
The coefficients of degrees \(2,1,0\) of the two cubic polynomials
differ by terms of orders at least \(-r/2,-3r/2,-5r/2\),
respectively, for \(r=e_0h\). Indeed they are
\(-\tau,A/c,-1/c\) and their primed counterparts. In the companion
basis of weights \(0,-r,-2r\), the two multiplication matrices
therefore differ by an operator of order at least \(-r/2\).
Here matrix order is the shift of the lattice chain divided by
its period. For odd \(p\) we replace the compact coefficient over
\(J\) by the ground one. The algebra \(EJ/J\) is a field of degree
three by coprimality. For \(p=2\) we replace the compact ground
coefficient by the inducing coefficient.

To justify either substitution, write \(G_1,G_2\) for the two
matrices, \(L_i\) for their fields, and \(x_i=\sum_{j=0}^2 a_jG_i^j\).
For a nonzero polynomial of degree at most two the valuation basis
gives
\[
 \operatorname{ord}(x_i)=\min_j\{v(a_j)-jr\},\qquad
 \operatorname{ord}(x_1-x_2)\ge\operatorname{ord}(x_1)+r/2 .
\]
The first assertion uses distinct fractional weights in the
ramified case and independence of the normalized residues in
the unramified case. The second follows by telescoping powers.
Since multiplication by \(x_i\) shifts the chain exactly, the
estimate for \(x_i\), and then for \(x_i-1\) on principal units,
gives
\[
 L_1^\times H^-=L_2^\times H^-,\qquad
 U_{L_1}^1 H^+=U_{L_2}^1 H^+ .
\]
The trace law on \(H^+\) is unchanged because the difference
of the coefficients times a matrix of order \(>r/2\) has
positive order. Thus the original vector still has a scalar
action of the new principal units and the same ordinary law.
These are the properties used in the scalar tests. The support
and the mirabolic restriction used in Step~(1) are preserved
as well. In particular the scalar tests after replacement refer to the
same compact vector for all \(y\). Explicitly, if \(z_2=x_2-1\)
has positive order and \(x_1\) is obtained using the same polynomial,
then \(x_1\in U_{L_1}^1\) and
\(\operatorname{ord}(x_2 x_1^{-1}-1)\ge
\operatorname{ord}(z_2)+r/2>r/2\). Thus the scalar on \(x_2\)
is the scalar on \(x_1\) times the ordinary character on
\(x_2 x_1^{-1}\). This argument requires no isomorphism between
\(L_1\) and \(L_2\).

\proofstep{4}{Transport of labels}\hypertarget{proofstep:7339744}{}
For odd \(p\) let \(\Lambda_J\) be the resulting scalar on
\(U_{EJ}^1\). The coefficient \(U\) is now defined over \(F\).
The scalar formulas \eqref{eq:calculation-331} and
\eqref{eq:calculation-333}, the centre and the generation
argument of Step~(2) determine \(\Lambda_J\). Since \(C_J\)
and \(\psi_J\) are invariant, so is \(\Lambda_J\) under
\(\Gal(EJ/E)=\Gal(J/F)\).

For a ground test \(\mu\) of height below \(h\) the lower ratio
upstairs is the square of the ground ratio by Step~(3).
For a test of height above \(h\), induction gives
\[
 \frac{w_J(C_J\mu_J)}{w_J(\mu_J)^3}
 =\frac{w_F(C\mu)}{w_F(\mu)^3}
  \frac{w_F(C\mu\kappa)}{w_F(\mu\kappa)^3}.
\]
The two ground quotients coincide by \eqref{eq:calculation-333},
since \(\kappa\) is trivial on \(N(1+U/y)\). On ground arguments
the additive, central and norm-character terms upstairs are
the squares of their ground values. Hence
\(\Lambda_J|_{U_E^1}=\Lambda^2\) on the generators of Step~(2)
and therefore throughout \(U_E^1\). For \(x\in U_{EJ}^1\) we obtain
\[
 \Lambda_J(x)^2=\Lambda_J(x\sigma x)
               =\Lambda(N_{EJ/E}x)^2 .
\]
The values have odd prime-power order, so
\(\Lambda_J=\Lambda\circ N_{EJ/E}\) on principal units.
This uses a separable quadratic extension of \(E\), including
when \(E/F\) is inseparable. For \(p=2\), comparison with the
Tate versions of the same two scalar formulas now gives
\(\Lambda=\xi\) on \(U_{E_0}^1\). We take \(E=E_0\) in this case.

For a tame or unramified quadratic induction
\(S=\Ind_{K/F}\theta\) of positive minimal depth \(t\), compare
the compact coefficient with an ordinary coefficient of \(\theta\).
Low variations and the centre give agreement of the norms to
relative order \(t/2\) and of the traces to order \(-t/2\).
In weights \(0,-t\) this gives the same matrix bound \(-t/2\).
Indeed the two changed entries in the last column have
orders at least \(-3t/2,-t/2\), and the upper entry gains \(t\)
in the chain. The preceding substitution with powers \(0,1\)
therefore gives the coefficient \(-V\). In the ramified case
the lower and higher scalar tests supply the odd principal
grades and the centre supplies the even ones. In the unramified
case the centre and a nonscalar residue span each grade.
The rank-two scalar formulas give \(\Theta=\theta\) on \(U_K^1\)
and \(\Theta|_{F^\times}=\eta=\theta|_{F^\times}\kappa_{K/F}\).
In Step~(1) we use the compact calculation with these aligned
coefficients throughout.

For \(p=2\), the restriction \(S_E\) has coefficient
\(-V\) and principal label \(\Theta_E=\Theta\circ N_{KE/K}\).
At integral \(t\) apply the unramified quadratic induction
comparison before and after tame cubic restriction. The trace
character and the ordinary coefficient lift by the tame norm.
The leading residue remains quadratic since the residue
extension has odd degree and the ramification index is odd.
At half-odd-integral \(t\) this is
Proposition~\ref{prop:tamelabel} on principal units.

\proofstep{5}{Arithmetic evaluation by quadratic induction}\hypertarget{proofstep:7342324}{}  In odd residue characteristic take \(J=K\) the quadratic inducing field and \(\theta\) at coefficient \(-V\). Induction gives \(w(CS)/(w(C)w(C\kappa_{K/F}))\) as the lower ratio \eqref{eq:calculation-331} over \(K\) for \(\theta\). Indeed the virtual representation
\(C_K\otimes(\theta-1)\) has rank zero and induces to
\(CS-C-C\kappa_{K/F}\). In \(EK=E\otimes_F K\) the two
computations used in the scalar formula are
\[
 N_{EK/E}(1-V/U)=P(U)/U^2,\qquad
 N_{EK/K}(U-V)=-Q(V).
\]
The first transports the principal label by Step~(4).
The second is the determinant of the cubic multiplication
matrix over \(K\). If \(E/F\) is purely inseparable then
\(Q(X)=X^3-B\) and this determinant is \((U-V)^3=B-V^3\).
Only \(K/F\) enters the Weil induction. The ratio is therefore
\(\psi_F(-3a)\Lambda(P(U)/U^2)^{-1}\theta(-Q(V))^{-1}.\)
The corresponding ground ratio \(w(C\eta)/w(C)\) is
\(\psi_F(-3a)\Lambda(1-a/U)^{-1}\eta(-Q(a))^{-1}\), since \(-a\) is a coefficient of \(\eta\) on the stated subgroup. The tame ratio \(w(C\kappa_{K/F})/w(C)=\kappa_{K/F}(B)^{-1}\) converts \(\theta(-Q(V))^{-1}\) exactly to \(\Theta(-Q(V))^{-1}\), as \(-Q(V)/B\) is a principal unit. This proves \eqref{eq:calculation-332}.

For \(p=2\), induction gives the left hand side of \eqref{eq:calculation-332} as
\begin{equation*}
\fitmath{.987\linewidth}{\frac{w_E(S_E\xi)}{w_E(\xi)w_E(\eta_E\xi)} .}
\end{equation*}
Apply \eqref{eq:calculation-333} to the numerator relative to \(w_E(\xi)^2\), with \(G=-V,\ y=U\), and its one-dimensional version to the remaining quotient, with \(G=-a\). Equivalently for the latter use the Tate lower variation of \(\xi\) by \(\eta_E\). The common centre and additive phases cancel, leaving
\begin{equation*}
\fitmath{.987\linewidth}{\Theta_E(1-V/U)^{-1}\,
  \eta_E(1-a/U)\,
  \xi\!\left(\frac{P(U)}{P_0(U)}\right)^{-1}.}
\end{equation*}
Here the quadratic norm from \(KE/E\) of \(1-V/U\)
is \(P(U)/U^2\). In the purely inseparable case \(a=0\),
\(V^2=b\), and this is exactly \((1-V/U)^2\). The
other two norms to \(K,F\) give \(-Q(V)/B,-Q(a)/B\), respectively. The common ground factors cancel, proving \eqref{eq:calculation-332} in every residue characteristic. Unequal slopes supply trivial Euler factors and the conductor, and scaling uses the matched determinants.

\end{proof}

\begin{proposition}[Quadratic tests above the cubic depth]\label{calcs:A4.31}\label{calc:307br}
Let \(C\) be a scalar-minimal cubic parameter of depth \(h\ge0\), and let \(S\) be any irreducible quadratic parameter of depth \(t>h\). Then
\[
\gamma(s,\pi_C\times\pi_S,\psi)
=\gamma(s,C\otimes S,\psi),
\]
with the full individual epsilon factor, including when \(S\) is not scalar-minimal.
\end{proposition}
\begin{proof}
First suppose \(h=n/3>0\). Step~(5) treats \(h=0\).
We use Proposition~\ref{calc:307bl}'s coefficient and label transport, the unitary normalization and additive conductor \(\pp_F\).

Keep \(U,E,Q(X)=X^3-\tau X^2-dX-B,\Lambda\) from Proposition~\ref{calcs:A4.30}, and set \(\delta=\det C\), \(Q_0(X)=X^2(X-\tau)\). Write \(S=S_0\alpha\) with \(S_0\) scalar-minimal of depth \(r\le t\), taking \(\alpha=1\) when \(r=t\). If \(r<t\), \(t\) is integral and \(\alpha\) has height \(t\). Take coefficient \(-y\) for \(\alpha\) on units of order \(>t/2\), using zero for the trivial character. For \(S_0\) of positive depth take its true coefficient \(-V_0\) in \(K\), with principal field scalar \(\Theta_0\). At depth zero take any unramified quadratic integral unit \(V_0\) of regular residue, \(K\) the unramified quadratic and \(\Theta_0=1\) on principal units, using the finite cuspidal seed. Put
\begin{equation*}
\fitmath{.987\linewidth}{V=V_0+y,\quad P(X)=X^2-aX-b=\operatorname{charpoly}(V),\quad
 \Theta=\Theta_0(\alpha\circ N_{K/F})\ \text{on }U_K^1,\qquad
 M(V)=Q(V)Q_0(V)^{-1}.}
\end{equation*}
Thus \(v_F b=-2t,\ v_Fa\ge-t\); for \(r<t\) the leading element of \(V\) is scalar. We prove the exact quotient
\begin{equation}\label{eq:calculation-335}
\fitmath{.86\linewidth}{\frac{w(CS)}{w(S)^2 w(\delta S)}
             =\Lambda(P(U))^{-1}\delta(P(\tau))\Theta(M(V))^{-1}.}
\end{equation}
The first argument is ground times a principal unit, the last a principal unit.

\proofstep{1}{Vectors and scalar actions}\hypertarget{proofstep:7347601}{}  We use the cubic chain in the basis \(1,U,U^2\) with weights \(0,-h,-2h\) in ground orders, and the same chain for the companion
\begin{equation*}
\fitmath{.987\linewidth}{U_0=\begin{pmatrix}0&0&0\\1&0&0\\0&1&\tau\end{pmatrix}}
\end{equation*}
on \(1\boxplus1\boxplus\delta\). Both have normalized Whittaker vectors ordinary on chain orders \(>h/2\), with the right generic upper law already on orders \(\ge h/2\). For the genuine vector use Lemma~\ref{calcs:A4.29}. For the reference use the opposite Borel section supported on the lower Borel times the ordinary subgroup, with inducing characters \(1,1,\delta\) in that order, and ordinary character at \(U_0\). The intersection law follows from the trace of \(U\) on central units of order \(>h/2\). Its Whittaker integral at one is the volume of the ordinary upper group by triangular elimination. In each case project on the upper group at orders \(\ge h/2\) to the generic character, retaining the value at one. The ordinary law survives, since commutators with that upper group have order \(>h\).

For any polynomial \(P'=X^2-a'X-b'\) with \(v_Fa'\ge-t,\ v_F b'=-2t\), these vectors act on the right at \(P'(U),P'(U_0)\) respectively by \(\Lambda(P'(U)),\delta(P'(\tau))\). Indeed after division by \(-b'\) both matrices are congruent to the identity in positive chain order. For the reference the lower triangular matrix normalizes the ordinary group and character and has diagonal entries of equal absolute value, giving exactly the inducing scalar. The upper projection preserves these actions by the following observation, also used for the test. If a chain unit congruent to one in positive order commutes with the coefficient \(G\) of order \(\ge-h\), then its commutator with an upper element \(1+X\) of order \(\ge h/2\) belongs to the ordinary subgroup. The linear trace at \(G\) of the difference of \(X\) and its conjugate is zero by commutation. Products involving that difference and \(X\) have order \(>h\), hence the commutator's ordinary character is trivial.

For the test, in the basis \(1,V\) use chain weights \(0,-t\) in ground orders. We need a normalized opposite Whittaker vector \(W_S\), ordinary on orders \(>t/2\) at \(-V\), generic on the upper subgroup of orders \(\ge t/2\), and a right eigenvector of \(M(V)\) with scalar \(\Theta(M(V))\). This is the genuine ordinary seed and the upper projection just described when \(r=t\), since \(M(V)-1\) has order at least \(2(t-h)>0\). For \(r<t\), write the old companion as
\(V_0=\left(\begin{smallmatrix}0&b_0\\1&a_0\end{smallmatrix}\right)\)
in \(1,V_0\), and put \(A=V_0+yI\). Keep this basis temporarily,
but use the new weights \(0,-t\). In either chain \(A\) and
\(A^{-1}\) have orders \(-t,t\). Indeed \(v_F(b_0)\ge-2r\),
\(v_F(a_0)\ge-r\), so in the new chain the upper entry has order
\(\ge t-2r>-t\) and the lower entry has order \(-t\).
In the old chain \(yI\) dominates. In both chains the adjugate
has order \(-t\) and \(v_F(\det A)=-2t\).
It follows that \(M(A)-I\) has order at least \(2(t-h)>0\)
in both chains. Thus \(M(A)\) is a principal field unit acting on
the old vector twisted by \(\alpha\) by the prescribed
\(\Theta\), including at \(r=0\) by first-congruence invariance.

Let \(W\) be that twisted opposite vector normalized at one.
On the new group \(H\) of orders \(>t/2\) put
\(\chi(k)=\psi_F(-\tr(A(k-I)))\), a character by the strict
inequality. For \(l=(u,0;x,v)\in H\) the old lower law applies
since the diagonal increments have orders \(>t/2\) and
\(v_F(x)>3t/2\). Thus
\[
 W(l)=\psi_F(-b_0 x-a_0(v-1))\,\alpha(uv)=\chi(l).
\]
At depth zero the displayed additive factor is one.
Here the cross term \(y(u-1)(v-1)\) has positive order.
Every \(k\in H\) factors as an upper unipotent times such an \(l\)
in \(H\), by elimination at the unit \(k_{22}\).
Since \(A_{21}=1\), left equivariance gives \(W(k)=\chi(k)\).
Consequently the projection for probability Haar measure
\[
 W_1(g)=\int_H \chi(k)^{-1}W(gk)\,dk
\]
has \(W_1(1)=1\). Commutation with \(A\) and normalization of
\(H\) preserve the \(M(A)\)-scalar. Project once more to the opposite
upper character on orders \(\ge t/2\). Left equivariance preserves
the value at one, and the commutator argument above preserves both
the ordinary law and the scalar. Denote the result by \(W_2\).
Finally \(c=n_2(y)\) is a new chain unit, \(c^{-1}Ac=V\) in
companion notation, and
\(W_S(g)=W_2(cgc^{-1})\) has all the required laws, since \(c\)
centralizes the upper unipotent subgroup.

\proofstep{2}{Exact support and division}\hypertarget{proofstep:7351999}{}  Define
\begin{equation*}
\fitmath{.987\linewidth}{L=\lfloor h/2\rfloor+1,\quad D=\lfloor3h/2\rfloor+1,\quad
 \mathcal B=\{(u,0;x,v):u,v\in U_F^L,\ x\in\pp_F^D\}.}
\end{equation*}
Both cubic vectors on lower representatives in the original integral have exactly this support, of value one. Indeed the right tests in positions \(12,23\) have
parameter order \(\ge-h/2\), and in position \(13\) order
\(\ge-3h/2\). Write \(H=(u,0;x,v)\). At \(\diag(H,1)\) conjugation
of the right \(13\) and \(23\) subgroups gives the differences
\(xz\) and \((v-1)w\) between the two generic phases.
Hence \(x\in\pp^D,\ v\in U^L\). Remove \((1,0;x,v)\)
on the right by ordinariness and test \(12\) for \(u\).
At \(\diag(1,H)\) the top row is multiplied by \(H^{-1}\).
The \(13\) and \(12\) tests now give differences
\(-xz/(uv)\) and \((u^{-1}-1)w\), respectively. Thus
\(u^{-1}-1\in\pp^L,\ x/(uv)\in\pp^D\), hence \(x/v\in\pp^D\).
Remove \(x/v\) on the right and test \(23\) for \(u/v-1\),
which gives \(v\in U^L\). Thus again the support is exactly \(\mathcal B\), and the values are \(\psi_F(d x+\tau(v-1))\) and \(\psi_F(\tau(v-1))\), respectively.

First take \(P'=P\) and translate both vectors by \(1+bE_{13}+aE_{23}\) as in Proposition~\ref{calcs:A4.30}. The original integrals coincide. In the dual division use
\begin{equation*}
\fitmath{.987\linewidth}{D_1=n_2(a-\tau)(-Q(V))^{-1},\quad
 D_0=n_2(a-\tau)(-Q_0(V))^{-1},}
\end{equation*}
where field elements denote their multiplication matrices. They have equal absolute determinant and \(D_1=D_0 M(V)^{-1}\). At common \(H\in\mathcal B\) the test values therefore differ by \(\Theta(M(V))^{-1}\). The difference of removed cubic rows is \((0,d)\), giving the phase \(\psi_F(-d x/(uv))\). Together with the ordinary cubic phases it disappears since \(v_F d\ge-2h\) and \(D+L>2h\). The remaining quotient is exactly \eqref{eq:calculation-335}.

\proofstep{3}{Nonvanishing without a genericity assumption}\hypertarget{proofstep:7353649}{}  The common original integral at the indicated translate could a priori vanish. Allow all perturbations
\begin{equation*}
\fitmath{.987\linewidth}{a'=a+\alpha_1,\quad b'=b+\beta_1,\qquad
    v_F\alpha_1\ge-t/2,\quad v_F\beta_1\ge-3t/2.}
\end{equation*}
Write \(V'=V+Z\) in companion matrices, \(Z=(0,\beta_1;0,\alpha_1)\) of chain order \(\ge-t/2\). The polynomial division is a matrix identity also for this perturbed companion; no field or representation is changed. Both \(V,V'\) are invertible chain shifts of order \(-t\), and \(Q_0(V'),Q(V')\) have the expected orders and equal absolute determinants since \(h<t\). The two new dual translations satisfy
\(D'_1=D'_0 M(V')^{-1}\) by the same division.
Even if \(V'\) generates no field, writing
\(R=M(V')M(V)^{-1}\) gives
\(M(V')^{-1}=M(V)^{-1}R^{-1}\).
Thus only the right action of \(R^{-1}\) on the fixed test
remains to be computed.

Here \(M(V')M(V)^{-1}-I\) has order at least \(2(t-h)+t/2>t/2\). Indeed expand
\(M(V)=I-(dV+B I)V^{-2}(V-\tau I)^{-1}.\)
Each occurrence of \(Z\) improves the order by at least \(t/2\); terms with at least two have order \(>t\). Hence the extra test scalar in the inverse comparison is
\(\psi_F(\tr(V\,\mathrm d M_V[Z]\, M(V)^{-1}))\)
by the ordinary law; the order of the two right factors is immaterial by cyclicity and commutation with \(V\). This phase exactly cancels the change in the cubic scalars. We give the determinant calculation over the ground field.
Write \(\varepsilon^2=0\) and perturb \(V\) by
\(\varepsilon VZ\). For a rational function \(A\) regular at
\(V\), the product and inverse rules give
\(\mathrm d A_V[VZ]=V\,\mathrm d A_V[Z]\). Thus the required
trace is the coefficient of \(\varepsilon\) in
\[
 \frac{\det M(V+\varepsilon VZ)}{\det M(V)} .
\]
For the numerator polynomial \(Q\) of \(M\) we use
\(\det Q(W)=N_{E/F}\det_E(W-UI)\) for a two by two matrix \(W\).
This is the determinant of \(W\otimes1-1\otimes U\) computed
in the power basis, by block elimination with the companion
matrix. It holds over the dual numbers as well.
The coefficient of \(\varepsilon\) in \(N(1+\varepsilon x)\)
is \(\Tr x\) by the determinant of multiplication. Consequently
the contribution from \(Q\) is
\[
 \Tr_{E/F}\tr((V-UI)^{-1}VZ)
 =3\tr Z+\Tr_{E/F}\bigl(U\tr((V-UI)^{-1}Z)\bigr).
\]
The denominator \(Q_0\) contributes
\(3\tr Z+\tau\tr((V-\tau I)^{-1}Z)\).
The two constant terms cancel in all characteristics.
Differentiating \(\det(V-uI)=P(u)\) in direction \(Z\) gives
\[
 \tr((V-uI)^{-1}Z)=-\frac{\alpha_1u+\beta_1}{P(u)}
                 =\frac{P'(u)}{P(u)}-1
 \qquad(u=U,\tau),
\]
where \(P'\) denotes the perturbed polynomial. Both increments
have order \(\ge t/2>h/2\). The inverse genuine label and the
direct reference label therefore give the negative of the
trace in the test scalar. No separability of \(E/F\) is used.
This proves that \eqref{eq:calculation-335}'s quotient is unchanged for every perturbation.

Finally average the original integral times \(\psi_F(-a')\) over these two additive ideals. Its integrand on \(\mathcal B\) before averaging is
\(\psi_F(b'x+a'(v-1))W_S(u,0;x,v).\)
Orthogonality imposes \(v_Fx>3t/2,\ v_F(v-1)>t/2\). These entries can now be removed on the right by test ordinariness, canceling the remaining phase exactly: factor the matrix as \(\diag(u,1)(1,0;x,v)\). The upper test projection forces \(v_F(u-1)>t/2\) for a nonzero value at \(\diag(u,1)\), and that value is one. The average is the positive volume of this smaller box. Some perturbed original integral is nonzero, proving \eqref{eq:calculation-335} compactly by the functional equation and multiplicativity.

\proofstep{4}{Weil evaluation by induction}\hypertarget{proofstep:7356485}{}  At odd residue characteristic write \(S_0=\Ind_{K/F}\theta_0\) with its common principal-unit coefficient data from Proposition~\ref{calcs:A4.30}, allowing depth zero. Thus \(S=\Ind_{K/F}\theta\), \(\theta=\theta_0\alpha_K\), of height \(e(K/F)t\) with coefficient \(-V\) and \(\theta=\Theta\) on principal units. Apply \eqref{eq:calculation-333} over \(K\) to \(C_K\) against \(\theta\), then divide by the corresponding one-dimensional formula for \(\delta_K\) at coefficient \(\tau\) against \(\theta\). For the latter, its trace law on orders \(>e(K/F)h/2\) suffices even if \(\delta\) has smaller height. The additive and central terms cancel. To apply the transport, take the norm of \(1-U/V\) over the
cubic and the quadratic factors in turn. The determinants give
\[
 N_{E\otimes K/K}(1-U/V)=Q(V)/V^3,\qquad
 N_{E\otimes K/E}(1-U/V)=P(U)/(-b).
\]
Replacing \(U\) by the reference \(0,0,\tau\) gives
\(Q_0(V)/V^3\) and \(P(\tau)/(-b)\), the two zero terms
contributing one. All these ratios are principal since \(t>h\).
The quotient on \(K\) therefore contributes
\(\theta(M(V))^{-1}\). Proposition~\ref{calcs:A4.30} identifies
the cubic evaluation with \(\Lambda(P(U)/(-b))\), and the
ground evaluation is \(\delta(P(\tau)/(-b))\).
The ground factors cancel. Explicitly,
\[
 \Ind_{W_K}^{W_F}\bigl((C_K-2\cdot1-\delta_K)\otimes\theta\bigr)
   =CS-2S-\delta S .
\]
The input has rank zero, so the local induction constant cancels,
giving \eqref{eq:calculation-335}. In the purely inseparable cubic
case \(\tau=d=0\) and \(Q(V)/V^3=(1-U/V)^3\), again the
multiplication determinant over \(K\).

In residue characteristic two write \(C=\Ind_{E/F}\xi\) with the aligned inducing coefficient \(U\) and \(\xi=\Lambda\) on principal units. We use the quadratic transport in Proposition~\ref{calcs:A4.30} for \(S_0\) over \(E\), with the unramified inducing presentation retained also at \(r=0\), and then twist by \(\alpha_E\). Thus the shifted quadratic coefficient is \(-V\) and its principal character is \(\Theta\circ N_{KE/K}\). The lower formula \eqref{eq:calculation-331} applies for \(S_E\) against \(\xi\) and for \(S\) against \(\delta\) at coefficient \(\tau\). For a nonminimal test use the true chain of \(S_0\) in that test, taking the ordinary grade strictly above half the dominating scalar height in chain orders. The scalar-leading shift \(-V\) is invertible of that order and its residual subgroup has order at least half the dominating height. The extra lower character is linear there, and the relative shift is a principal field unit acting by the stated character. This proves the same formula without a minimality assumption on \(S\). For a depth-zero core write \(S_0=\Ind_{K/F}\theta_0\).
Mackey restriction gives
\(S_E=\Ind_{KE/E}(\theta_0\circ N_{KE/K})\otimes\alpha_E\).
Here \(KE/E\) is unramified quadratic since \(f(E/F)\)
is odd. The induced representation may be reducible. Indeed,
when \(E/F\) is totally ramified the norm \(N_{KE/K}\)
on units reduces to cubing, which can destroy regularity.
For example, when \(|k_F|=2\), every character of \(k_K^\times\)
has trivial cube. We need only the induced presentation. Put
\(\phi=(\theta_0\circ N_{KE/K})\alpha_{KE}\).
Induction in dimension zero gives exactly
\[
 \frac{w_E(S_E\xi)}{w_E(S_E)}
  =\frac{w_{KE}(\phi\,\xi_{KE})}{w_{KE}(\phi)}.
\]
Compare these two ordinary Tate tests on \(KE\). Their common
induction constant has canceled. The character
\(\theta_0\circ N_{KE/K}\) is tame and is trivial on principal units.
The shifted coefficient \(-V_0-y\) is valid because the integral
summand is invisible on the required positive ordinary grades.
Thus the same principal-unit calculation gives the required ratio.
The ground lower ratio against \(\delta\) is obtained by the
corresponding Tate test on \(K\).

The ratio \(w(CS)/w(S)^3\) equals \(w_E(S_E\xi)/w_E(S_E)\) times \(w_F(S\otimes\Ind_{E/F}1)/w_F(S)^3\). In the latter tame permutation quotient the determinant is evaluated inversely at \(N_{K/F}(-V)=-b\), by tame twisting with the positive-depth irreducible \(S\) and its actual standard tame variations. For all these algebras apply 4.6 directly to \(\Ind_{E/F}1-3\) against the positive-depth input. Its determinant evaluation is fixed by the actual tame variations at \(-b\), including when a scalar dominates, by the standard determinant coset argument. Dividing the lower formulas just given cancels the common additive phase \(\psi_F(2\tau)\). The norm of \(1-U/V\) to \(K\) is \(Q(V)/V^3\), and the norm of \(1-\tau/V\) gives the reference denominator \(Q_0(V)/V^3\) in that label. The remaining character quotient is \(\xi(P(U))^{-1}\delta(P(\tau))\), and the permutation determinant at \(-b\) converts \(\xi(P(U))^{-1}\) to \(\Lambda(P(U))^{-1}\), since \(P(U)/(-b)\) is principal and \(\delta=\xi|_{F^\times}\det(\Ind_{E/F}1)\). This proves \eqref{eq:calculation-335} also for \(p=2\).

All determinant powers in the compact comparison agree with those of the reference. The distinct input depths give the required conductor and trivial Euler factors arithmetically, and the matched central characters give arbitrary additive scaling. 

\proofstep{5}{The depth-zero cubic with a positive-depth test}\hypertarget{proofstep:7344023}{}  The preceding calculation applies also at \(h=0<t\), without identifying any cubic field coefficient. For both cubics we take the same auxiliary nilpotent companion \(U=U_0\), \(Q=Q_0=X^3,\ \tau=d=B=0\). The actual cubic has the finite cuspidal Whittaker seed inflated to \(\GL_3(\OO)\), with value one at identity, fixed by the first congruence and right generic on \(N(\OO)\). For the reference \(1\boxplus1\boxplus\delta\) the opposite Borel section with first congruence and the upper projection has the same properties, since \(\delta\) is tame. These are exactly the two ordinary and upper laws used for the support proof, now \(L=D=1\). For every perturbation above, \(P'(U_0)/(-b')\) belongs to the first congruence since \(v(a'/b')\ge t>0\). Thus the two right scalars are identically \(\delta(-b')\), and the dual matrices and row phases agree. The positive average in Step~(3) still applies without change. Consequently the compact quotient in \eqref{eq:calculation-335} is one. The arithmetic quotient is one by \cite[4.6]{DeligneHenniart} applied to the tame virtual representation \(C-2-\det C\) against \(S\). This proves the depth-zero comparison including scalar-nonminimal tests. Only the case \(h=t=0\) needs the separate finite comparison \eqref{calc:302c}, Proposition~\ref{calc:255ye}.
\end{proof}

\begin{lemma}[Cubic and quadratic parameters at equal odd depth]\label{calcs:A4.32}\label{calc:307bo}
If the cubic and quadratic inputs are scalar-minimal of the same positive odd integral depth, their compact and arithmetic pair factors agree, including the individual sign. Both Euler factors are one.
\end{lemma}
\begin{proof}
Suppose \(h=t\) is odd and both inputs are scalar-minimal. We retain the notation of Proposition~\ref{calc:307bl}. Both actual coefficients have unramified fields with regular leading residues. Both Weil inputs are unramified inductions of characters \(\xi,\theta\) of these fields at the corresponding heights: for prime ranks a fractional slope occurs in the totally ramified case, while at positive integral scalar minimum the regular unramified type has full unramified self-twist order by compact induction, hence so does its matched parameter under the twist-compatible lower-rank bijection of \S\ref{sec:inputs}. Clifford theory then gives the inductions. Indeed twisting the type by any unramified character of the prime order is trivial on its inducing group by the determinant valuations there.

For clarity, the ground tame comparison in
\eqref{eq:calculation-334} applies here and at even integral
depth in every residue characteristic. Compare the compact
polynomial directly with that of the inducing coefficient over
the ground field. The norm and centre give the first two bounds.
For \(\ell=h\), the auxiliary heights are
\(b_\nu<\lceil h/2\rceil\), hence \(b_\nu<h/2\).
Thus the ratio at \(G+y\) and \(G\) gives the third bound
directly by low variation, with no quadratic extension or
extraction of a square root. The matrix substitution and the
lower and higher scalar tests then identify the principal
characters. In the unramified cubic the residues
\(1,\bar g,\bar g^{-1}\), with \(g=\varpi^hG\), span every
principal grade by the degree of \(\bar g\). For the quadratic
the trace and norm already suffice for substitution. Thus we
can use genuine inducing coefficients \(U,-V\). At this odd level the ordinary and residual subgroups coincide. The type labels are characters on the entire field groups, and the single-coset standards imply
\begin{equation*}
\fitmath{.987\linewidth}{\Lambda|_{\OO_E^\times}=\xi|_{\OO_E^\times},
       \qquad \Theta|_{\OO_K^\times}=\theta|_{\OO_K^\times}.}
\end{equation*}
Indeed for twists with coefficient \(y\) of order \(\ge-h\), the single-coset formula at \(U+y\), relative to the one at \(U\), gives equality on \(1+y/U\), also at exact height \(h\). The Tate test for \(\xi\) uses that same coefficient under the unramified norm; there are no residual digits. Likewise use \(-V+y\) in rank two. Principal units are already known. Ground units agree by the centre since the permutation determinants are unramified. For clarity let \(u\) be the leading residue of the coefficient
in degree \(j\), and \(q=|k|\). The shifts give exactly the \(q\)
distinct classes
\[
 \mathcal A=\{[1+c/u]:c\in k\}\subset k_j^\times/k^\times .
\]
In degree two these generate by cardinality, since \(q>(q+1)/2\).
In degree three they omit the point \([1/u]\) of the projective
line of \(L=\langle1,1/u\rangle_k\). If \(z\notin k^\times\),
then \(zL\ne L\), since \(k[z]=k_3\) admits no invariant plane
in its multiplication representation. Hence \(L\cap zL\)
has dimension one, and a nonidentity quotient of two classes
of \(\mathcal A\) determines both classes uniquely. Thus
\(\mathcal A\mathcal A^{-1}\) has \(1+q(q-1)\) elements.
This exceeds \((q^2+q+1)/3\), even for \(q=2\), and the ambient
group has odd order. The shifts therefore generate it.

Now \eqref{eq:calculation-332} holds compactly without change. The leading residues of \(U,V\) have coprime degrees three and two, so \(P(U),P_0(U),-Q(V),-Q(a)\) have the expected orders \(-2h,-2h,-3h,-3h\). All needed field elements act by characters. The opposite Borel reference matrix still normalizes the ordinary subgroup, since \(B^{-1}Q(V_0)\) has entries in the chain order and unit determinant. On the dual support the lower increments have orders \(\ge(h+1)/2\) and \(v_F x\ge h+(h+1)/2\). Thus after upper elimination the test is ordinary there and the phase discrepancy has order at least one. These strict bounds hold on the original support as well.

For the arithmetic ratio set \(L=EK\). Over \(K\), \(C_K\) is induced by \(\xi\circ N_{L/E}\) at coefficient \(U\). Its standard ratio for \(\theta\) is the single-coset Tate quotient at \(U-V,U\). Explicitly it equals
\(\psi_F(-3a)\xi(P(U)/U^2)^{-1}\theta(-Q(V))^{-1}.\)
Here \(U-V\) retains its order by the coprime degrees, and both norm lifts are ordinary on the common half-depth subgroup. The ground scalar ratio for \(\eta\) is \(\psi_F(-3a)\xi(1-a/U)^{-1}\eta(-Q(a))^{-1}\). As in Proposition~\ref{calcs:A4.30}, induction contributes the extra unramified discriminant ratio \(\kappa_{K/F}(B)^{-1}\), converting \(\theta(-Q(V))^{-1}\) to \(\Theta(-Q(V))^{-1}\) since \(-Q(V)/B\) is a unit. This proves \eqref{eq:calculation-332}. The tensor is induced from the character on \(L\) with coefficient \(U-V\), hence has the asserted Swan and trivial Euler factor. The opposite coprime ranks on the compact side give trivial Euler factor, so the functional-equation calculation, including the equal determinant valuations in the two comparisons, supplies the full signed identity.
\end{proof}

\begin{lemma}[The residual identity at equal even depth]\label{calcs:A4.33}\label{calc:307bp}
For scalar-minimal cubic and quadratic inputs of the same positive even integral depth, the pair comparison reduces to the equality of the compact and arithmetic finite quadratic sums below. Their conductor and Euler factors already agree.
\end{lemma}
\begin{proof}
Let \(h=t=2m>0\) with both inputs scalar-minimal. As at equal odd level, the Weil inputs are unramified inductions \(\xi,\theta\) from \(E,K\) and the compact and arithmetic coefficients can be aligned, with equal principal-unit labels by Proposition~\ref{calc:307bl}. Scale the additive character to conductor ideal \(\pp^{2m+1}\), hence the corresponding coefficients \(U,-V\) are integral, with regular residues in the degree-three and degree-two fields. We use their integral companion bases. Let \(k\) denote the residue field, \(q=|k|\), \(k_j/k\) its degree-\(j\) extension and \(\Psi(x)=\psi_F(\varpi^{2m}\tilde x)\) the residual additive character. Write the same letters for coefficients and polynomials in residue formulas. The comparison at this level reduces to a finite identity depending only on \(k,\Psi,\bar U,\bar V\) and two specified quadratic refinements. We give details to allow a change of characteristic without any large-ramification hypothesis.

\proofstep{1}{Finite type operators and their commutators}\hypertarget{proofstep:7366874}{}  For \(j=3,2\), let \(G=U,-V\) respectively, and write \(\chi=\xi,\theta\), \(\rho\) for the corresponding genuine compact type. Define
\begin{equation}\label{eq:calculation-336}
\fitmath{.86\linewidth}{\begin{aligned}
 R_G(X)&=\psi_F(-\varpi^m\tr G\tilde X)
                   \rho(1+\varpi^m\tilde X),\quad X\in M_j(k),\\
 T_G(c)&=\chi(\tilde c)^{-1}\rho(M_{\tilde c}),\qquad c\in k_j^\times .
 \end{aligned}}
\end{equation}
The first lift is a matrix lift, the second a field unit. These are independent of lifts by the ordinary law and equality of principal-unit labels. The second is trivial on ground residue units by the centre. We have
\(R_G(X)R_G(Y)=\Psi(\tr GXY)R_G(X+Y).\)
The radical of the commutator pairing is \(k[G]\), by nondegeneracy of matrix trace and regularity. On that radical \(R_G(Z)=f_G(Z)\) is the scalar
\begin{equation*}
\fitmath{.987\linewidth}{\chi(1+\varpi^m\tilde Z)\,
                  \psi_F(-\varpi^m\Tr G\tilde Z).}
\end{equation*}
Thus \(f_G(Z+W)=f_G(Z)f_G(W)\Psi(-\Tr GZW)\). The finite Heisenberg representation with this central law is unique by the nondegenerate quotient pairing. The compact type restricts to it, by the simple-type Heisenberg construction at this minimal even level (the unramified maximal type has degree-one residual field representation). Explicitly the quotient has dimension \(j^2-j\); the strictly upper matrices form a half-dimensional isotropic space modulo the field, with trivial cocycle on that space by the companion subdiagonal. Their fixed line in \(R_G\) is unique. Denote by \(e_G\) a unit vector on it.

The scalar standards determine the operators \(T_G\) from this same finite data. For \(y\in k\) choose a scalar twist \(\mu\) of coefficient \(\tilde y\) on \(U_F^{m+1}\) and write \(f_y\) for its analogous function on \(k\), using the trivial twist at zero. Put
\begin{equation*}
\fitmath{.987\linewidth}{F_y(X)=f_y(\tr X)\Psi(y e_2(X)),\qquad
 D_y=\sum_{X\in M_j(k)} F_y(X)^{-1} R_G(X)^{-1},\qquad
 d_y=\sum_{Z\in k_j} F_y(M_Z)^{-1} f_G(Z)^{-1}.}
\end{equation*}
Then
\begin{equation}\label{eq:calculation-337}
\fitmath{.86\linewidth}{T_G(1+y/G)=D_0^{-1}D_y\, d_0/d_y .}
\end{equation}
To check this, use the standard inverse-trace test on \(1+\varpi^{m+1}M_j(\OO_F)\) with Fourier shift \(G+\tilde y\), which is a unit. Its residual variables are \((G+\tilde y)(1+\varpi^m\tilde X)\); the extra scalar on the residual determinant, after removal of its linear phase, is exactly \(F_y(X)\) by the second-minor expansion. In the dual coefficient the inverse matrix therefore gives \(D_y\rho(G+\tilde y)^{-1}\) after extraction of the scalar \(\psi_F(\tr(G+\tilde y))\mu(N(G+\tilde y))^{-1}\). The direct coefficient uses the identity. This works for every pair of vectors of the type, so the displayed operator is scalar. The Tate test for \(\chi\mu_{\rm field}\) gives the same external scalar and \(d_y\chi(G+\tilde y)^{-1}\); the residual norm uses \(M_Z\) in place of \(X\). Taking ratios to \(y=0\) removes all measures and induction constants. The operators and sums being divided by are invertible or nonzero by the functional equations. Equality of scalar standards proves \eqref{eq:calculation-337}.

Every refinement of the indicated linear coefficient can be matched on another field with the same residue field: prescribe on \(1+\varpi^m\tilde Z\) the product \(f_G(\bar Z)\psi_F(\varpi^m\Tr G\tilde Z)\). The refinement law is precisely multiplicativity there, and this character extends to the multiplicative field. The same argument applies to each \(f_y\). Thus the right side of \eqref{eq:calculation-337} is matched under a unitary equivalence of the finite Heisenberg representations. The projective count in Lemma~\ref{calcs:A4.32} shows that the indicated arguments and ground units generate \(k_j^\times\), so all torus operators match.

\proofstep{2}{The compact finite sum}\hypertarget{proofstep:7370848}{}  We use the compact Whittaker seeds obtained by integrating the matrix coefficient of \(e_G\) against the respective upper character, normalized at one. Their support is in \(N J\), and on the type group \(J\) their values are the matrix coefficients of \(e_G\): the upper intersection with \(J\) is exactly the upper congruence of grade \(m\) by the fixed first vector, and the required character there follows from \eqref{eq:calculation-336}. For the cubic, on lower representatives of the original mirabolic integral only \(g\in1+\varpi^{m+1}M_2(\OO_F)\) contributes. Indeed the last row first forces the lower representative into grade \(m\) by the field last-row functional, as in the proof of Proposition~\ref{calcs:A4.3}. At that grade the normalized coefficient vanishes unless the residue of the upper-left two-by-two block increment belongs, after embedding in rank three, to the upper space plus the field. This follows from the commutator pairing with the upper fixed line. Its bottom row is zero, forcing its field component to vanish, and the lower representative then has zero increment. Thus after the translation \(1+bE_{13}+aE_{23}\) of Proposition~\ref{calcs:A4.30} the original product is constant \(\psi_F(a)\) on exactly that congruence.

In the dual division of Proposition~\ref{calcs:A4.30} the first-vector argument gives \(H=1+\varpi^m\tilde X\) on lower representatives with \(X\) lower triangular of size two. We use \(iX=\diag(0,X)\), \(s=a-\tau\), \(r=(-s,d-\tau s-b)\). Extract
\(\xi(P(U))^{-1}\theta(-Q(V))^{-1}\)
from the two inverse field factors. Both are units by the coprime residue degrees. The upper phases are \(\psi_F((rH^{-1})_1-s)\). The linear trace in the two matrix factors is exactly
\begin{equation*}
\fitmath{.987\linewidth}{\tr(U i\tilde X)-
  \tr(V n_2(-s)\tilde X n_2(s))=r\tilde X e_1 .}
\end{equation*}
This cancels the linear term of the removed row. The quadratic term is \(\Psi(rX^2e_1)\) and higher terms vanish since \(3m\ge2m+1\). Every lower digit has the same quotient measure as the original congruence; all determinants used in the changes of variables are units. The centred functional equation therefore gives the external factor
\begin{equation*}
\fitmath{.987\linewidth}{\xi(P(U))^{-1}\theta(-Q(V))^{-1}
                      \psi_F(2\tau-3a)}
\end{equation*}
times the following finite number, with inner products linear in the first entry:
\begin{equation}\label{eq:calculation-338}
\fitmath{.86\linewidth}{\mathcal D=\sum_{X\ {\rm lower}}\Psi(r X^2 e_1)
  \langle R_U(iX)T_U(P(U))^{-1}e_U,e_U\rangle
  \langle R_{-V}(n_2(-s)Xn_2(s))T_{-V}(-Q(V))^{-1}e_{-V},e_{-V}\rangle .}
\end{equation}
\proofstep{3}{The arithmetic Tate sum over \(k_6\)}\hypertarget{proofstep:7373560}{}  Let \(L=EK\). The tensor is induced by \(\xi_L\theta_L\) with coefficient \(U-V\) a unit. Its centred Tate sum at this shift has the same external factor. Write \(t_j(Z),b_j(Z)\) for the trace and second elementary coefficient of multiplication by \(Z\in k_6\) over \(k_j\). The remaining factor, including the unramified degree-six induction constant \(-1\) at this odd additive exponent, is
\begin{equation}\label{eq:calculation-339}
\fitmath{.86\linewidth}{-q^{-3}\sum_{Z\in k_6}
  f_U(t_3(Z))^{-1}f_{-V}(t_2(Z))^{-1}
   \Psi\!\left(-\Tr_{k_3/k}(U b_3(Z))
              +\Tr_{k_2/k}(V b_2(Z))\right).}
\end{equation}
This is the residual \(1+\varpi^m\tilde Z\) expansion of the two norm lifts. In particular the quotient of the compact and arithmetic expressions depends only on the stated finite data. The full Euler and conductor assertions follow from the coprime ranks, the unit shift and the corresponding determinant valuations.

\hypertarget{proofstep:7374553}{}It remains to equate
\eqref{eq:calculation-338} and~\eqref{eq:calculation-339}.
We prove this finite identity separately.
\end{proof}

\begin{lemma}[Equality of the cubic and quadratic residual sums]\label{calcs:A4.34}\label{calc:255yb}
At a common positive even scalar-minimal depth, the compact and arithmetic residual sums in Lemma~\ref{calcs:A4.33} agree over the ground field. A local unramified cubic extension proves the equality in both even and odd residue characteristic, including residue characteristic three. Hence the full individual cubic by quadratic factors agree.
\end{lemma}
\begin{proof}
We give the uniform calculation of the remaining sum in Lemma~\ref{calc:307bp} over the original field. It uses only \eqref{eq:calculation-336}--\eqref{eq:calculation-339}, rank-two and rank-three standard factors, and multiplicativity. In particular we do not realize the finite data over a Laurent series field.

First let \(a(Z)\) be the summand of \eqref{eq:calculation-339}
before the factor \(-q^{-3}\). In each relative algebra
\(b_j(Z+W)-b_j(Z)-b_j(W)=t_j(Z)t_j(W)-t_j(ZW)\).
The two products of traces cancel by the refinement laws, giving
\[
 a(Z+W)=a(Z)a(W)\Psi\bigl(\Tr_{k_6/k}((U-V)ZW)\bigr).
\]
Since \(U-V\ne0\), summing first in \(W\) in the squared
absolute value leaves only \(Z=0\). Hence the unnormalized
sum has absolute value \(q^3\), including in characteristics
two and three.

Steps~(1)--(3) treat residue characteristic two. Step~(4)
gives the changes for odd residue characteristic, including three.

\proofstep{1}{A trace basis in residue characteristic two}\hypertarget{proofstep:7375645}{}  Put \(F'=F_3\), unramified cubic, \(k'=k_3\), \(q'=q^3\). There is a conjugate basis \(e_1,e_2,e_3\) of \(k'/k\) with
\begin{equation*}
\fitmath{.987\linewidth}{\Tr e_i=1,\qquad
 \Tr(e_i e_j)=\delta_{ij},\qquad
 s_2(e_i)=0}
\end{equation*}
where \(s_2\) is the second elementary coefficient. Indeed the polar form of \(s_2\) on the trace-zero plane is the nondegenerate trace pairing. Choose \(z\) on it with \(s_2(z)\ne0\), and rescale to \(s_2(z)=1\) by perfection. Then \(e=1+z\) has trace one and \(s_2(e)=0\). The traces of the products with its other conjugates are \(s_2(e)\) and \(\Tr(e^2)=1\), giving the basis.

Work with trace additive characters, and norm-pull the inducing characters to the corresponding étale algebras over \(F'\). The quadratic remains a field and the cubic splits. For the middle refinement of any one of the original characters, including scalar ones, we claim
\begin{equation*}
\fitmath{.987\linewidth}{f_{G,F'}\left(\sum_i e_i Z_i\right)
                        =\prod_i f_{G,F}(Z_i).}
\end{equation*}
For \(e_i Z\) choose product lifts. In the norm of \(1+\varpi^m\widetilde e_i\widetilde Z\) the linear term uses the lifted trace, the quadratic term vanishes modulo \(\varpi^{2m+1}\) by \(s_2(e_i)=0\), and the cubic term vanishes since \(3m\ge2m+1\). The lifted trace is one modulo \(\varpi\); its higher digits cancel with the subtracted ordinary term. The cross terms of the refinement law are trivial by orthogonality. The argument works in the split algebra as well. For any quadratic polynomial form over \(k\) the trace of its value in this basis is the sum of its three values, by the same orthogonality.

\proofstep{2}{The split representation}\hypertarget{proofstep:7377362}{}  Over \(F'\) take the normalized principal series of the three distinct cubic inducing characters, each on its own factor. Here are the details ensuring that the finite computation applies. Write \(K_i=1+\varpi^i M_3(\OO_{F'})\), \(B\) for the upper Borel, \(N\) for its unipotent group and \(S\) for the matrix evaluating \(1,X,X^2\) at the three roots of the cubic. The roots and all their differences are units. Then \(SUS^{-1}\) is diagonal, and all southwest initial minors are units by the Vandermonde determinant. In particular \(S\in B(\OO) w n_0\) with \(w\) the long permutation and \(n_0\in N(\OO)\).

In the induced model take functions supported on \(B S K_m\) transforming on the right by the ordinary character of \(U\) on \(K_{m+1}\). The diagonal character gives exactly the required compatibility on \(B\cap S K_{m+1}S^{-1}\). There are \(q'^3\) free middle cosets, the dimension of the finite Heisenberg representation in \eqref{eq:calculation-336}. The commutator law is identical, and on the split radical the action is the product of the inducing characters divided by the ordinary phase. Split field units preserve this model. For a principal torus unit \(u\) and \(k=1+\varpi^m X\), the commutator \([u,k]\) belongs to \(K_{m+1}\). Modulo \(\pp^{2m+1}\) its increment is \(\varpi^m(\Ad(u)X-X)\), which pairs trivially with \(U\) by cyclic trace. Thus the action on every section is the same principal scalar as at \(S\), as required for the residual torus action. The upper residue algebra is complementary to the conjugated Borel by the integral big-cell decomposition. The opposite-character Jacquet functional is nonzero on this model: take the section supported on \(B S K_{m+1}\) nonzero at \(w n_0\). Its restriction to \(wN\) has support \(w n_0(N\cap K_{m+1})\) by integral triangular elimination, and the generic character cancels on that coset. Consequently the functional on the finite model is proportional to the unique normalized upper-fixed covector. The Whittaker vector from that line, normalized at one, has precisely the matrix coefficients in \eqref{eq:calculation-338} on \(K_m\) times the split torus units. In \eqref{eq:calculation-337} the same standard test works on this model: all three eigenvalues of \(U+y\), \(y\in k\), are units, and the product of the three Tate tests is the split étale test. Its normalization relative to \(y=0\) is exactly \eqref{eq:calculation-337}, by multiplicativity. For the genuine quadratic over \(F'\) use the ordinary calculation of Lemma~\ref{calcs:A4.33}.

For clarity the two integral support cuts in \eqref{eq:calculation-338} need no cuspidality of this principal series. At \(\diag(g,1)\) use right last-column increments of grade \(m+1\) and left genericity. They give the last row of \(g\) congruent to \((0,1)\) modulo \(\varpi^m\). On lower representatives \(g=(a,0;c,d)\), meaning rows \((a,0),(c,d)\), one now has \(c/d\in\pp^m\). We use left \(1+tE_{12}\) with \(t=\varpi^{m+1}(a/d)b,\ b\in\OO\). Its right conjugate is ordinary since the normalized block of \(g^{-1}E_{12}g\) is
\(\left(\begin{smallmatrix}c/d&1\\-(c/d)^2&-c/d\end{smallmatrix}\right)\) after multiplication by \(a/d\). Thus \(a/d\equiv1\bmod\pp^m\). The grade-\(m\) cut to \(m+1\) follows from the upper-fixed coefficient as in \eqref{eq:calculation-338}: the last row is cyclic for the companion even after splitting, so no nonzero polynomial multiplier has last row zero. The upper translation in Proposition~\ref{calc:307bl} does not affect this cut after moving its last column to the left.

At \(\diag(1,H)\) after the dual division, the multiplier removed on the right centralizes \(U\). Right first-row increments give \(H^{-1}(1,0)^{\mathsf t}\equiv(1,0)^{\mathsf t}\bmod\pp^m\). Thus for lower \(H=(a,0;c,d)\), \(a\equiv1\) and \(c/d\in\pp^m\). The same conjugate block in the last two positions gives \(a/d\equiv1\); the additional diagonal coefficient is multiplied by \(c/d\). This proves exactly the dual support bound. The row expansion, additive cancellation and quotient volumes of \eqref{eq:calculation-338} now apply over \(F'\).

\proofstep{3}{Tensor cubes under cubic extension}\hypertarget{proofstep:7381618}{}  In the trace basis the Heisenberg representation is the tensor product of three copies of the original one: the cocycle and the radical law factor, and dimensions agree. The upper-fixed unit line is the tensor product line. For ground \(y\), \(F_y,D_y,d_y\) in \eqref{eq:calculation-337} therefore become respectively a product, a tensor cube and a cube. Thus \(T_{G,F'}(w)=T_{G,F}(w)^{\otimes3}\) for every embedded \(w\in k[G]^\times\). Indeed it suffices to use \(w=1+y/G\) and ground scalars. These generate in degrees two and three by the projective count in Lemma~\ref{calcs:A4.32}.

Only the embedded torus elements \(P(U),-Q(V)\) of \eqref{eq:calculation-338} are required. The lower matrices and all their linear images in \eqref{eq:calculation-338} decompose componentwise. Its scalar quadratic phase factors, so \(\mathcal D'=\mathcal D^3\). In \eqref{eq:calculation-339} the relative traces are linear and the second coefficients are quadratic forms over \(k\) in fixed bases; after extension use the entire étale tensor algebra. Thus its normalized sum also cubes. The unramified sign is unchanged, since the degree-six field is replaced by three unramified quadratic factors. All external factors cube by norm and trace. Over \(F'\) equality is immediate from the three scalar twists of the genuine quadratic via local multiplicativity.

The two ground finite numbers belong to \(\mathbf Q(\mu_{2^\infty})\). The refinements have fourth powers one by their polar law. The Heisenberg model can be induced from the radical plus the upper isotropic group with these scalar values, using the coset basis and the upper-fixed vector supported on the identity coset. Formula \eqref{eq:calculation-337} and generation then put every needed torus matrix in this same field. There is no primitive cube root of unity in it. Equality of cubes proves \eqref{eq:calculation-338}=\eqref{eq:calculation-339} including the sign. This removes the appeal to the equal-characteristic theorem in Lemma~\ref{calcs:A4.33}.

\proofstep{4}{Cubic comparison in odd residue characteristic}\hypertarget{proofstep:7383942}{}  We use \eqref{eq:calculation-336}--\eqref{eq:calculation-339} and the preceding split representation, support proof, and generation by ground shifts. Only the choice of trace basis and the last removal of the cube need adjustment.

For odd \(p\) choose the ordinary coefficients in the given unramified fields so that
\(f_G(Z)=\Psi(-\Tr(G Z^2)/2).\)
Indeed the quotient by this refinement is additive, and changing the lift \(G\) by \(\varpi^m H\) multiplies it by \(\Psi(-\Tr(HZ))\). Trace duality gives the choice even when \(p\) divides the field degree. This affects neither the field nor its principal action nor the character on \(K_{m+1}\). We use the companion basis for the chosen lift. Choose the auxiliary scalar refinements in \eqref{eq:calculation-337} homogeneous in the same way, so \(F_y(X)=\Psi(-y\tr(X^2)/2)\).

The separable cubic trace form admits an orthonormal basis. Its discriminant is the square of the determinant of the embedding matrix, and Frobenius acts by a three-cycle so that determinant belongs to \(k^\times\). Diagonalize and pair any two nonsquare entries after rescaling them equal. Every \(u\in k^\times\) is a sum of two squares, by intersection of the squares including zero with their translate reflected about \(u\). Thus a pair of equal nonsquares is equivalent to a pair of ones. No trace-one condition on the basis vectors is needed here. Indeed for \(Z\) in the extended residue algebra put \(t=\Tr Z\), \(b=e_2(Z)\) relative to the old algebra. Expansion of the norm gives for the lifted refinement
\begin{equation*}
\fitmath{.987\linewidth}{f_G(t)\Psi(\Tr_{k[G]/k}(G b))
        =\Psi(-\Tr_{k[G]/k}(G(t^2-2b))/2).}
\end{equation*}
Since \(t^2-2b=\Tr(Z^2)\), this factors in any orthonormal basis. This calculation also applies to the auxiliary scalar twists. Accordingly \eqref{eq:calculation-337} tensors, \eqref{eq:calculation-338}, \eqref{eq:calculation-339} cube, and equality over the cubic extension follows from the three quadratic standards just as above.

Here is a uniform way to remove the cube in odd characteristic. Each nonzero side has phase in \(\mu_4\). In fact the summand just computed is now
\(\Psi(\Tr_{k_6/k}((U-V)Z^2/2))\).
The trace form of \(k_6/k\) has nonsquare determinant since
Frobenius acts by a six-cycle on the rows of the embedding
matrix. Multiplication by \(U-V\) contributes its norm to
the determinant, and \(2^{-6}\) is a square. With the initial
minus in \eqref{eq:calculation-339}, the one-variable Gauss
identity therefore gives the arithmetic value
\(\chi_k(-N_{k_6/k}(U-V))\), where \(\chi_k\) is the
quadratic character of \(k^\times\). For \eqref{eq:calculation-338} write each needed torus operator as a product of the generators in \eqref{eq:calculation-337} and their inverses. Since \(D_y\rho(G+\tilde y)^{-1}\) is scalar in the unitary model, an inverse \(D_y^{-1}\) is a positive real multiple of \(D_y^*\). Each \(d_y\) is a nonzero homogeneous quadratic sum. Expand all remaining \(D_y\) and adjoints using their own independent matrix variables. For any product of \(R_G(X_i)^{\pm1}\) the coefficient at \(e_G\) vanishes unless the signed sum of the \(X_i\) belongs to the sum of the strictly upper space and \(k[G]\), by the maximal isotropic property. On that linear subspace it is the exponential of a homogeneous quadratic form. Indeed the cocycle is bilinear, inversion contributes only the diagonal of that cocycle, and splitting into the upper and field components is linear with homogeneous scalar \(f_G\) on the latter. The term \(rX^2e_1\) and all substitutions in \eqref{eq:calculation-338} are homogeneous quadratic or linear. Thus, apart from the indicated scalar factors, the entire expansion is a single homogeneous quadratic sum on a vector space, with no linear term. Diagonalization, also for degenerate forms, gives phase in \(\mu_4\) by the one-variable Gauss identity. The cubed identity and the absolute value computed above give nonvanishing on both sides. A fourth root of unity with cube one is one. This avoids all exceptional torus cases and requires no exclusion of \(p=3\).
\end{proof}

\subsection{The remaining pairs}
\begin{corollary}[Removing a scalar term at equal depth]\label{cor:cubic-equal-scalar}
Suppose \(C\) is scalar-minimal and \(C,S\) have the same positive
depth \(h\). If \(S\) is not scalar-minimal, then the comparison for
\(C\otimes S\) follows from the case of a strictly lower quadratic test.
\end{corollary}
\begin{proof}
\hypertarget{proofstep:7388423}{}Choose \(\nu\) with \(d(S\nu)<h\).
Then \(d(\nu)=h\). The depth of \(C\nu^{-1}\) is at most \(h\)
by the filtration and at least \(h\) by scalar minimality. Apply
Proposition~\ref{calc:307bl} to \(C\nu^{-1},S\nu\). The inverse
twists cancel on both sides of the comparison.
\end{proof}

\begin{theorem}\label{thm:constituents}
Let $\pi$ and $\tau$ be supercuspidal over a nonarchimedean
local field, of ranks $r$ and two, with $r=2,3$. Write
$A=\rec_{r,F}(\pi)$ and $B=\rec_{2,F}(\tau)$ for the standard
parameters. Then
\[
 \begin{aligned}
 L(s,\pi\times\tau^\vee)&=L(s,A\otimes B^\vee),\\
 \eps(s,\pi\times\tau^\vee,\psi_F)
       &=\eps(s,A\otimes B^\vee,\psi_F).
 \end{aligned}
\]
\end{theorem}
\begin{proof}
In characteristic two the two comparisons are
Corollary~\ref{cor:local-quadratic-pairs} and
Theorem~\ref{thm:local-cubic-quadratic-pairs}.
We treat the other fields here.

\proofstep{1}{Euler factors}\hypertarget{proofstep:7389978}{} 
For unequal ranks the Euler factors of the pair and its dual
are one by Lemma~\ref{rev-unequal-ranks}. For equal ranks a
nonzero inertia Hom space occurs precisely for unramified
translates. Indeed both restrictions are one Frobenius orbit,
and the extension of a constituent to its stabilizer is unique
up to unramified twist. If $A=B\otimes\unr_F(z)$ and the
torsion number is $d$, Frobenius acts on the $d$ constituent
intertwiners as a $d$-cycle times $z$. The factor is
$(1-z^dq^{-ds})^{-1}$. This is the equal-rank supercuspidal
factor of \cite{JPSS}, since the standard bijection preserves
unramified twists and their stabilizers.

\proofstep{2}{Quadratic pairs}\hypertarget{proofstep:7390639}{} 
We apply Lemma~\ref{lem:two-dihedral} whenever the characteristic
is different from two and both parameters are induced from quadratic
extensions. This includes every pair in odd residue characteristic,
by tame induction in degree two.

Over a finite extension of $\mathbf Q_2$, reduce the two inputs
to odd quadratic cores or unramified inductions by moving one
scalar character across the pair. For an unramified induction
against an odd core use the two depth orders in \S\ref{sec:qpair-mixed}. For two
odd cores use Proposition~\ref{calcs:A2.8} for different depths and for a dominating
scalar. At equal depth put $m=2a-1$ for the common odd Swan
and use the companion distance $d$ of \S\ref{sec:qpair-mixed}. Distance two has a
single cell. For $3\le d\le a+1$ the surviving quotient is
$U_E^{a-d+2}/U_E^a$. The finite calculation in Proposition~\ref{calcs:A2.11} computes its Fourier
sum, with the middle Gauss factor when $d-2$ is odd.
At $d\ge a+2$, including coincident companions, the two
characters have a common ordinary group. We apply Proposition~\ref{calcs:A2.9} and
the separate tame dual calculation Lemma~\ref{calcs:A2.10}. At a nonnormal
cubic step these computations use the valuation correction
of Proposition~\ref{prop:tamelabel}. They give individual
values, including the sign in the finite sum. This argument
uses no comparison of pairs as part of the standard rank-two
input.

\proofstep{3}{Cubic pairs}\hypertarget{proofstep:7392060}{} 
Choose a common twist making the cubic scalar-minimal.
The standard conductors make the same choice valid on both sides.
Write \(C\) for the resulting cubic, \(S\) for the dual of the
translated quadratic, and \(h,t\) for their depths.
If \(h=t=0\), use \eqref{calc:302c}. For \(t<h\) and \(t>h\)
apply Propositions~\ref{calc:307bl} and~\ref{calc:307br}, respectively.
The latter includes \(h=0<t\).

Suppose \(h=t>0\). By Corollary~\ref{cor:cubic-equal-scalar} we
may assume both inputs scalar-minimal. Their common depth is integral,
since \(3h\) and \(2h\) are integers. The two regular residue orbits
have lengths three and two, hence are disjoint. For odd \(h\) apply
Lemma~\ref{calcs:A4.32}. For even \(h\), Lemma~\ref{calcs:A4.33}
reduces the comparison to the two finite sums and
Lemma~\ref{calcs:A4.34} equates them. Finally \eqref{calc:299a} and
determinant covariance recover all spectral parameters and additive
characters.
\end{proof}

\chapter{Proof of the main theorem}\label{ch:completion}

We combine the constructions of Table~\ref{tab:all-cases}.
The explicit inverses give bijectivity, and the local converse
theorem gives uniqueness. We then use the Langlands classification
to extend the correspondence to all irreducible admissible
representations and their Weil--Deligne parameters.

\section{Completion of the correspondence}\runningguide{Part \thepart\quad\S\thesection\qquad Completion of the correspondence}
\label{sec:assembly}

\subsection{The supercuspidal correspondence}
The following proposition concerns $\operatorname{char}F=2$.

\begin{proposition}[Comparison on the irreducible-inertia stratum]
\label{rev-irr-comparison}
The Fourier maps of Theorems~\ref{thm:odd-fourier-bijection},
\ref{rev-even-swan-two-comparison} and~\ref{rev-even-higher-comparison}
give a bijection on the stratum with
trivial unramified self-twist group. They preserve determinants and
the local factors of all supercuspidal tests of ranks one and two.
\end{proposition}
\begin{proof}
Choose a scalar twist of least Swan conductor. For $t(\pi)=1$,
Proposition~\ref{prop:quartic-automorphic-self-twists} gives a
totally ramified quartic parameter field, and
Lemma~\ref{rev-even-automorphic-minimum} shows that the possible
automorphic minima are odd, two, or $2m$ with $m\ge3$ odd.
Proposition~\ref{rev-twist-minimal} gives the same list for
$d(\Sigma)=1$. At odd minimum Lemma~\ref{lem:quartic-odd-type-exhaustion}
puts every source in the domain of Theorem~\ref{thm:odd-fourier-bijection};
Corollary~\ref{cor:odd-no-unramified-self-twist} also identifies
the self-twists directly from its standard factor. Proposition~\ref{rev-odd-covariance-result}
extends it to the full orbits: if two odd representatives differ by
a twist of Swan \(h\), then \(4h<s\) for their odd minimum \(s\).
Indeed equality is impossible by parity and a larger twist would give
the even Swan \(4h\) on both sides. Thus the covariance covers all
overlaps between two choices of odd representative.
Theorems~\ref{rev-odd-scalar-comparison}
and~\ref{rev-odd-quadratic-comparison} give the two comparisons.

At Swan two, Lemma~\ref{rev-even-compact-orbits} exhausts the
automorphic types up to tame twist; Theorem~\ref{rev-even-swan-two-comparison}
supplies the correspondence with the Frobenius correction of
Lemma~\ref{rev-even-named-kl-sign}. At higher even minimum every
source satisfies the total ramification and level hypotheses of
Proposition~\ref{rev-even-recover-input}. Its recovered input gives
the inverse in Theorem~\ref{rev-even-higher-comparison}, which
also supplies the two factor comparisons.
\end{proof}

\subsection{Independence and the inverse}\label{sec:glue}
\begin{lemma}[The common choice of a minimizer]\label{lem:loc-marks}
Consider the mixed dyadic stratum of trivial unramified
stabilizer and scalar minimum $2m$. For two parameters giving
the same quartic representation, one may use a common minimizing
scalar twist. If $m\ge5$, one may then use the same minimizing
quadratic test and the same ordinary presentation in
Proposition~\ref{prop:fixedmark}. For $m=1,3$ the inverse is
that of Theorem~\ref{thm:medge}.
\end{lemma}
\begin{proof}
The standard factors at every scalar twist give the same
conductor function. Choose a common minimizing translate.
The determinants agree with its central character. For $m=1,3$
the stated bijection applies directly, including the separate
list at $m=1$, where no inducing presentation is required.

Let $m\ge5$. At each original mark, Theorem~\ref{thm:signs}
compares the individual factors for every test. Use an additive
character of conductor ideal $\pp_F$. For $|z|=1$, replacing $Q$ by
$Q\otimes\unr_F(z^{-1})$ twists the dual test by $\unr_F(z)$.
By \eqref{eq:short-power} the resulting multiplier is
$z^{S(Y,Q)}$ on the Weil side and $z^{S(\Pi,Q)}$ on the
automorphic side. The factors are nonzero, so the two parameters
and the common representation have the same pair-conductor
function. By Lemma~\ref{lem:ball} its minimum is $2m+u$ with
$0<u<2m$ odd, attained at a quadratic $T_0$ of Swan $m$.

Fix an ordinary presentation $\mathfrak a$ of this $T_0$.
Both parameters now belong to the domain of $F_{\mathfrak a}$.
For each, Theorem~\ref{thm:signs} at the new mark gives the
same individual factors as before. The argument with $z$ also
gives all conductors, including those for character tests.
Lemmas~\ref{rev-all-normalizations} and~\ref{lem:loc-converse}
therefore identify each new output with the original one.
Applying $I_{\mathfrak a}$ to that output recovers both
parameters by Proposition~\ref{prop:fixedmark}.
\end{proof}

\subsection{Proof of the supercuspidal correspondence}\label{subsec:quartic-proof}

We first verify the comparisons case by case. We then use the
inverses at a common choice of twist or minimizing test to prove
that the resulting map is a bijection.

\begin{proof}[Proof of Theorem~\ref{thm:main} on supercuspidals]
\emph{Construction and comparison.}
For \(p\ne2\), Theorem~\ref{thm:oddnative} proves the assertion
in both characteristics. Suppose that \(p=2\). By
Propositions~\ref{prop:inertia} and~\ref{prop:quartic-automorphic-self-twists}
the possible orders of the unramified stabilizer are the same on
both sides. If the order is four or two,
Proposition~\ref{prop:unramified-candidate-bijection} gives the
bijection on inducing orbits. Theorems~\ref{rev-unr-exhaustion}
and~\ref{rev-period-complete} give the comparison in characteristic
two and Theorem~\ref{thm:mixunr} gives it in characteristic zero.

If the stabilizer is trivial, Proposition~\ref{rev-twist-minimal}
and Lemma~\ref{rev-even-automorphic-minimum} give the same list of
scalar minima. In characteristic two the three Fourier constructions
give the required pairs by Proposition~\ref{rev-irr-comparison}.
In mixed characteristic Theorem~\ref{thm:modd} treats odd minima.
At scalar minimum $2m$ with $m\ge5$ odd,
Proposition~\ref{prop:fixedmark} gives the inverse at a fixed
mark and Theorem~\ref{thm:signs} gives the individual factors.
Theorem~\ref{thm:medge} treats $m=1,3$.

Each construction matches the determinant on units and on a
uniformizer. Transferring a scalar twist to the test extends
the comparison to the whole twist orbit. In the cases stated
in terms of individual central values, unramified variation
recovers the conductors by \eqref{eq:short-power}.
Lemma~\ref{rev-all-normalizations} now gives all spectral
parameters, all nontrivial additive characters and all generic
tests of ranks one and two, including the dual identities.

\emph{The inverse.}
We apply Proposition~\ref{prop:glue-choices}. For each parameter
the determinant and the individual factors determine the
supercuspidal representation by Lemma~\ref{lem:loc-converse}.
Conversely, two parameters giving the same representation have
the same scalar conductor function. We may therefore choose a
common minimizing twist. For a nontrivial unramified stabilizer
the full inducing orbit is recovered by
Proposition~\ref{prop:unramified-candidate-bijection}.
For a trivial stabilizer in characteristic two the inverses in
Proposition~\ref{rev-irr-comparison} recover the Frobenius action
as well as the restriction to inertia. In mixed characteristic
we apply Theorem~\ref{thm:modd} at an odd minimum and
Lemma~\ref{lem:loc-marks} at an even minimum. In each case the
common choice recovers the same parameter. The constructions
start from every object in their respective strata on either side.
This proves bijectivity.

\emph{Twists, duality and uniqueness.}
A twist of a matched pair is matched by transfer of the twist
to the test. The dual identities show that its contragredients
are matched as well. For a fixed parameter local converse gives
only one possible supercuspidal partner. This proves both
compatibilities and the uniqueness of the bijection.
\end{proof}

\subsection{Extension through the Langlands classification}

We retain the Weil--Deligne convention of
\S\ref{subsec:intro-theorem}. In particular $|\Phi_F|_F=q^{-1}$
and $\varrho(w)N\varrho(w)^{-1}=|w|_F N$ on the space $V$ of a
pair $(\varrho,N)$.

\begin{definition}
For $a\ge1$, the centred special representation $\Sp_a$
has basis $e_0,\ldots,e_{a-1}$ and operators
\[
 \varrho_a(w)e_j=|w|_F^{j-(a-1)/2}e_j,\qquad
 N_ae_j=e_{j+1}\quad(j<a-1),\qquad N_ae_{a-1}=0.
\]
For a supercuspidal representation $\pi$ of $\GL_r(F)$,
$\St(\pi,a)$ denotes the essentially square-integrable
representation associated with the centred segment
\[
 \pi|\det|_F^{-(a-1)/2},\
 \pi|\det|_F^{-(a-3)/2},\ \ldots,\
 \pi|\det|_F^{(a-1)/2}.
\]
\end{definition}

\begin{proposition}[Extension through the Langlands classification]\label{rev-segments}
The supercuspidal correspondence of Theorem~\ref{thm:main}, together
with the lower-rank correspondences, extends uniquely through
the Langlands classification to a bijection between all
irreducible admissible representations of $\GL_4(F)$ and all
four-dimensional Frobenius-semisimple Weil--Deligne
representations.  This extension preserves determinants,
quasi-character twists, contragredients and the rank-one and
rank-two local-factor identities of Theorem~\ref{thm:main}.
\end{proposition}

\begin{proof}
Every Frobenius-semisimple Weil--Deligne representation of
dimension four has a decomposition
\begin{equation*}
 \bigoplus_i\Sigma_i\otimes\Sp_{a_i},\qquad
 \Sigma_i\in\mathcal G_{r_i}^0(F),\qquad
 \sum_i a_ir_i=4,
\end{equation*}
unique up to rearranging the summands.
Put $\pi_i=\rec_{r_i,F}^{-1}(\Sigma_i)$.
Write each $\St(\pi_i,a_i)$ as a unitary
essentially square-integrable representation twisted by a real
power of $|\det|_F$.  Order these powers decreasingly and take
the unique irreducible Langlands quotient of their normalized
parabolic induction.
For a common real exponent the centred segments, after
removal of that exponent, are pairwise unlinked. Indeed two
on the same integral cuspidal line then have the same centre,
so one contains the other. Their product is irreducible,
tempered and independent of the order by the segment
classification \cite{Zelevinsky}. Grouping equal exponents
in this way gives strictly decreasing exponents for
\cite[Theorem~3.5]{Konno}. Uniqueness there and uniqueness of
the multiset of segments give injectivity.
Conversely, the Langlands data of an irreducible admissible
rank-four representation recover the essentially square-integrable
factors, their supercuspidal members and hence the summands $\Sigma_i\otimes\Sp_{a_i}$.  This proves surjectivity.
If some $r_i=4$, the dimension identity forces $a_i=1$
and there is no other summand; all other cases use only the
lower-rank correspondences.

Since $\det\varrho_a=1$, the central quasi-character of
$\St(\pi_i,a_i)$ equals the determinant of
$\Sigma_i\otimes\Sp_{a_i}$.  A quasi-character twist translates every real exponent by the
same amount and twists each supercuspidal member. For duality,
\(\St(\pi_i,a_i)^\vee=\St(\pi_i^\vee,a_i)\) by essential square
integrability and the dual cuspidal support, since the centred
string reverses under negation. On the parameter side
\(\Sp_a^\vee\simeq\Sp_a\) by reversing the dual basis and
alternating its signs.

To pass to the quotient, write \(I_P(\tau_\lambda)\) for the
standard module after grouping equal real exponents. Here \(\tau\)
is tempered and \(\lambda\) records the decreasing exponents.
By \cite[Corollary~3.2(ii)]{Konno} the quotient is the image of
the intertwining operator into \(I_{\bar P}(\tau_\lambda)\).
Dualizing this inclusion gives a quotient of
\(I_{\bar P}((\tau^\vee)_{-\lambda})\), since smooth duality
is exact on admissible representations and commutes with normalized
induction. This is standard for the opposite parabolic. Reversing
the blocks gives the decreasing order for the negated exponents,
so uniqueness of the quotient gives the asserted contragredient.

For local factors, use
\begin{align*}
 L(s,(\varrho,N))
  &=\det\!\left(1-q^{-s}\varrho(\Phi_F)
                 \mid(\ker N)^{I_F}\right)^{-1},
       \\
 \eps(s,(\varrho,N),\psi_F)
  &=\eps(s,\varrho,\psi_F)
    \det\!\left(-q^{-s}\varrho(\Phi_F)
                 \mid V^{I_F}/(\ker N)^{I_F}\right).
\end{align*}
These are the monodromy extension of the fixed Weil local
constants.  For a single segment they give
\[
 L(s,\Sigma_i\otimes\Sp_a)
      =L(s+(a-1)/2,\Sigma_i).
\]
For a pair of segments, the centred decomposition is
\[
 \Sp_a\otimes\Sp_b
      \simeq\bigoplus_{j=0}^{\min(a,b)-1}\Sp_{a+b-1-2j}.
\]
Put $P=\Sigma_i\otimes B$ for the underlying pair of Weil
constituents, with a dual on $B$ if the test is dualized.
The pair Euler factor is therefore
\[
      \prod_{j=0}^{\min(a,b)-1}
             L(s+(a+b-2)/2-j,P).
\]
The linear group has the same formula by
\cite[Proposition~8.1 and Theorems~8.2 and~9.5]{JPSS}. The
gamma product, by \cite[Theorem~3.1(i)]{JPSS}, uses all shifts
$s+k+\ell-(a+b-2)/2$, $0\le k<a$, $0\le\ell<b$.
To see the precise monodromy sign on the Weil side, take one
centred string of highest weight $c=(a+b-2)/2-j$ in this
decomposition. Its kernel of monodromy has weight $c$.
For a Frobenius eigenvalue $\alpha$ on $P^{I_F}$, pair each
remaining weight $t=-c,-c+1,\ldots,c-1$ with weight $-1-t$
of the dual string and eigenvalue $\alpha^{-1}$ on the dual
coefficient space. With $x=\alpha q^{-s-t}$ the surplus Euler
quotient is
\[
                       (1-x)/(1-x^{-1})=-x .
\]
Its product is exactly the determinant on
$V^{I_F}/(\ker N)^{I_F}$, as an identity of rational functions
also at repeated eigenvalues. Thus multiplication of gamma
factors yields the correct epsilon factor with its sign.

It remains to insert the constituent comparisons. A quartic
constituent uses the supercuspidal result above. A pair with a
line uses a standard twist in the other rank. The remaining
pairs, of ranks $(2,2)$ and $(3,2)$, are covered by
Theorem~\ref{thm:constituents}. Multiplication over the segments
now proves both factor identities, including for nongeneric
quotients, whose factors are defined by their Langlands data.
This completes the proof of Theorem~\ref{thm:main}.
\end{proof}

\subsection{Uniqueness from the local identities}
\begin{corollary}\label{cor:classical-positive-characteristic}
With the fixed lower-rank correspondences there is at most one
correspondence satisfying the supercuspidal identities of
Theorem~\ref{thm:main} and the segment prescription of
Proposition~\ref{rev-segments}.
\end{corollary}
\begin{proof}
Theorem~\ref{thm:main} fixes the supercuspidal correspondence.
Proposition~\ref{rev-segments} then fixes the image of each
multiset of segments.
\end{proof}

\section*{Acknowledgements}
This work builds on the author's earlier work on local epsilon factors,
local Fourier transform, and the explicit local Langlands correspondence
for $\GL_3$.  GPT was used extensively in the development of the project,
including in checking calculations, organizing and revising the manuscript.

\end{document}